\documentclass[11pt,openany]{book}
\usepackage{manuscript}
\title{The Moduli of Pasting Diagrams for \texorpdfstring{$(\infty,n)$}{(infinity,n)}-Categories}
\author{Pablo Bustillo Vazquez\texorpdfstring{%
  \thanks{PhD candidate in Mathematics, Northwestern University. Email: \protect\href{mailto:pbustillo@u.northwestern.edu}{\protect\nolinkurl{pbustillo@u.northwestern.edu}}}%
  \kern0.44em\raisebox{0.05ex}{\Large$\curvearrowright$}\kern0.42em\neuralneticon}{ (acting on AI)}}
\date{}
\usepackage{header-cache}
\begin{document}
\bibc{AF15}{AF15}
\bibc{AF18}{AF18}
\bibc{AFR18a}{AFR18a}
\bibc{AFR18b}{AFR18b}
\bibc{AFT17}{AFT17}
\bibc{AGG15}{AGG15}
\bibc{Aki69}{Aki69}
\bibc{AL20}{AL20}
\bibc{AM20}{AM20}
\bibc{Bat98}{Bat98}
\bibc{Bat10}{Bat10}
\bibc{BD95}{BD95}
\bibc{BD98}{BD98}
\bibc{BEBdBP24}{BEBdBP24}
\bibc{Bén67}{B{\'{e}}n67}
\bibc{Ber02}{Ber02}
\bibc{Ber07}{Ber07}
\bibc{BHS25}{BHS25}
\bibc{BK23}{BK23}
\bibc{BMS24}{BMS24}
\bibc{BMW12}{BMW12}
\bibc{BR13}{BR13}
\bibc{BR20}{BR20}
\bibc{Bre93}{Bre93}
\bibc{Bry01}{Bry01}
\bibc{BS25}{BS25}
\bibc{BS26}{BS26}
\bibc{BSP21}{BSP21}
\bibc{Bur93}{Bur93}
\bibc{BV73}{BV73}
\bibc{Cam22}{Cam22}
\bibc{Cam23b}{Cam23a}
\bibc{Cam23c}{Cam23b}
\bibc{CH21}{CH21}
\bibc{Cha26}{Cha26}
\bibc{CJY03}{CJY03}
\bibc{CKM25}{CKM25}
\bibc{Col18}{Col18}
\bibc{DD21}{DD21}
\bibc{DD22}{DD22}
\bibc{DI04}{DI04}
\bibc{Dor18}{Dor18}
\bibc{Dri98}{Dri98}
\bibc{DS11}{DS11}
\bibc{Dun88}{Dun88}
\bibc{FJ11}{FJ11}
\bibc{FN62}{FN62}
\bibc{For22}{For22}
\bibc{Fri20}{Fri20}
\bibc{FV15}{FV15}
\bibc{FZ00}{FZ00}
\bibc{GCKT18}{GCKT18}
\bibc{GH15}{GH15}
\bibc{GJ09}{GJ09}
\bibc{GL25a}{GL25}
\bibc{GPS95}{GPS95}
\bibc{Gra74}{Gra74}
\bibc{Gro61}{Gro61}
\bibc{GRW17}{GRW17}
\bibc{GU71}{GU71}
\bibc{Gue20}{Gue20}
\bibc{Had24}{Had24}
\bibc{Hat02}{Hat02}
\bibc{Hau15}{Hau15}
\bibc{Hau17}{Hau17}
\bibc{Hau21}{Hau21}
\bibc{Hei23}{Hei23}
\bibc{Hei24}{Hei24}
\bibc{Hen19}{Hen19}
\bibc{HGN17}{HGN17}
\bibc{HK26}{HK26}
\bibc{HL23}{HL23}
\bibc{HORR22}{HORR22}
\bibc{HRV22}{HRV22}
\bibc{Jar04}{Jar04}
\bibc{Joh89}{Joh89}
\bibc{Joy02}{Joy02}
\bibc{JS91}{JS91}
\bibc{JS93}{JS93}
\bibc{JT07}{JT07}
\bibc{Jur26}{Jur26}
\bibc{Kar17}{Kar17}
\bibc{Law63}{Law63}
\bibc{Lei02}{Lei02}
\bibc{LMGR+24}{LMGR{$^{+}$}24}
\bibc{Lou24}{Lou24}
\bibc{Lou25}{Lou25}
\bibc{Lur08}{Lur08}
\bibc{Lur09}{Lur09}
\bibc{Lur17}{Lur17}
\bibc{Lur18}{Lur18}
\bibc{May72}{May72}
\bibc{ML78}{ML78}
\bibc{MZ08}{MZ08}
\bibc{Pow90}{Pow90}
\bibc{Pow91}{Pow91}
\bibc{Rap17}{Rap17}
\bibc{Rez00}{Rez00}
\bibc{Rez10}{Rez10}
\bibc{Rie99}{Rie99}
\bibc{RS72}{RS72}
\bibc{RV19}{RV19}
\bibc{Seg68}{Seg68}
\bibc{Seg74}{Seg74}
\bibc{Sie72}{Sie72}
\bibc{Sim98}{Sim98}
\bibc{Sim11}{Sim11}
\bibc{Ste93}{Ste93}
\bibc{Ste04}{Ste04}
\bibc{Str76}{Str76}
\bibc{Str87}{Str87}
\bibc{Str91}{Str91}
\bibc{Tam99}{Tam99}
\bibc{Toë05}{To{\"{e}}05}
\bibc{Ver04}{Ver04}
\bibc{Ver08}{Ver08}
\bibc{Web07}{Web07}
\bibc{Wei05}{Wei05}
\nn{}

\frontmatter
\maketitle

\begin{abstract}
    We develop the theory of computads and free $(\infty,n)$-categories, and of the shapes of their cells.
    Every $n$-cell of a free $(\infty,n)$-category factors, uniquely up to contractible choice, as an active functor from the $n$-globe to a free $(\infty,n)$-category, its \emph{molecule}, followed by a labelling of generators.
    Molecules form an $\infty$-category $\Mol_n$ with three equivalent definitions: as these shapes of cells, as the cells of the free $(\infty,n)$-category on the terminal computad, and as the closure of atoms and identities under composition.
    Adjoining the occurrences of subdiagrams enlarges $\Mol_n$ to $\Mol_n^+$.
    We prove that $\Mol_n$ and $\Mol_n^+$ are equivalent to $\infty$-categories of \emph{pasting diagrams}: piecewise-linear stratifications of $\mathbb{R}^n$ adapted to the coordinate flag, in which the generating $k$-cells are the strata of codimension $k$.
    Consequently, $(\infty,n)$-categories are the presheaves of spaces on pasting diagrams that satisfy excision along transverse cuts and univalence.
    We prove that a computad with discrete generators generates a gaunt $(\infty,n)$-category if and only if every molecule labelled in it has a contractible automorphism space, and that such computads are the homotopy polygraphs.
    We compute Segalification by iterating a necklace construction along active maps, and show that one step suffices on a molecule if and only if the strata of codimension $1$ to $n-2$ of its pasting diagrams are contractible.
    We compute univalent completion as a colimit over the presentations of a molecule as a localization of larger molecules.
    Finally, the product of pasting diagrams, sheared by a flag-positive linear map, realizes the Gray tensor product.
\end{abstract}

\begingroup
\setlength{\parskip}{0pt}
\setcounter{tocdepth}{1}
\linespread{0.97}\selectfont
\makeatletter
\pretocmd{\l@part}{\needspace{6\baselineskip}}{}{}
\pretocmd{\l@chapter}{\if@nobreak\else\needspace{3\baselineskip}\fi}{}{}
\makeatother
\tableofcontents
\endgroup
\begingroup 
\nn{}

\chapter*{Introduction}\addcontentsline{toc}{chapter}{Introduction}\label{chap:introduction}
\markboth{\MakeUppercase{Introduction}}{\MakeUppercase{Introduction}}
\begingroup
\ManuscriptIntroductionLayout

An algebraic structure is presented by operations and axioms, but it consists of everything its operations generate in the context where they can be combined.
In many cases this generated structure is a single computable object, and often a geometric one:
\begin{itemize}
  \item in a monoidal $(1,1)$-category, a monoid can be defined with a unit and multiplication satisfying two-sided unitality and associativity, but the structure generated is a collection of operations parametrized by the augmented simplex category $\Delta_a$ of finite ordinals and order-preserving maps \cite[{\S VII.5}]{ML78};
  \item the operations defining a category are organized by the simplex category $\Delta$  \cite[{Proposition~4.1}]{Gro61}, \cite{Seg68}, which can be understood geometrically as the category of points on a line, where points can split, disappear and escape to $\infty$, as illustrated in \lk{figure.0.2}{Figure\nobreakspace I.2\null };
  \item in a braided monoidal $(1,1)$-category, the automorphisms of the $k$-th tensor power of any object are parametrized by the braid group on $k$ strands \cite{JS93};
  \item in a symmetric monoidal $(\infty,1)$-category, the operations of a commutative monoid are parametrized by the category $\mathrm{FinSet}$ of finite sets;
  \item in a symmetric monoidal $(\infty,1)$-category, the $k$-ary operations of an $\mathbb E_n$-algebra are parametrized by the configuration space $\Conf_k(\R^n)$ of $k$ labelled points in $\R^n$ \cite{BV73}, \cite{May72}, assembling into the category of framed $n$-disks, the finite disjoint unions of $\mathbb{R}^n$ with framed embeddings \cite{AF15};
  \item in a semiCartesian category (symmetric monoidal category with terminal unit), commutative monoids are understood by the category $\mathrm{FinSet}_* = \Gamma^{\op}$ of pointed finite sets, on which Segal's $\Gamma$-spaces and Lurie's $\infty$-operads are built \cite{Seg74}, \cite{Lur17};
  \item in a Cartesian category (has finite products), Lawvere's theories precisely describe the categories parametrizing operations of various algebraic structures \cite{Law63};
  \item the cobordism hypothesis, conjectured by Baez and Dolan \cite{BD95} and formulated for $(\infty,n)$-categories by Lurie \cite[{Theorem~1.4.9}]{Lur08}, identifies the free symmetric monoidal $(\infty,n)$-category with duals on one object with the univalent completion of the $(\infty,n)$-category of framed bordisms.
\end{itemize}

This monograph computes the structure that composition in $(\infty,n)$-categories generates.
The aim is to have two things at once: a definition of $(\infty,n)$-categories that is not circular, and one that contains everything composition generates, instead of a family of shapes chosen for convenience.
The answer is a moduli space of \emph{pasting diagrams}: piecewise-linear stratifications of $\R^n$ in which the generating $k$-cells are strata of codimension $k$ (\lk{figure.0.1}{Figure\nobreakspace I.1\null }).
Pasting diagrams move by deformations and by directed families in which strata split, vanish or escape to infinity, and they form two simplicial spaces, $\PastR{n}$ of compact pasting diagrams and $\PastR[+]{n}$ of escaping ones.
On the algebraic side, every $n$-cell of a free $(\infty,n)$-category factors, uniquely up to contractible choice, into an active functor $c_n\actto P$ from the $n$-globe to a free $(\infty,n)$-category, followed by a labelling of the generators of $P$.
These shapes are the \emph{$n$-molecules}.
They form an $\infty$-category $\Mol_n$, which the occurrences of subdiagrams enlarge to an $\infty$-category $\Mol_n^+$; their definition refers to no geometry.

\begin{introresult}{Theorem A (Compact and Escape Moduli Theorems)}
  For every $n\geq0$, taking active--inert supports defines equivalences of complete Segal spaces
  \[
    \mol\colon\PastR{n}\xrightarrow{\;\simeq\;}\Mol_n,
    \qquad
    \mol\colon\PastR[+]{n}\xrightarrow{\;\simeq\;}\Mol_n^+.
  \]
  The second restricts to the first on active morphisms and identifies zooms into diagrams with occurrences of molecules.
  \hfill(\lk{theorem.15.4.2}{Theorem\nobreakspace 15.4.2\null }, \lk{theorem.19.7.2}{Theorem\nobreakspace 19.7.2\null })
\end{introresult}

\begin{figure}[tbp]
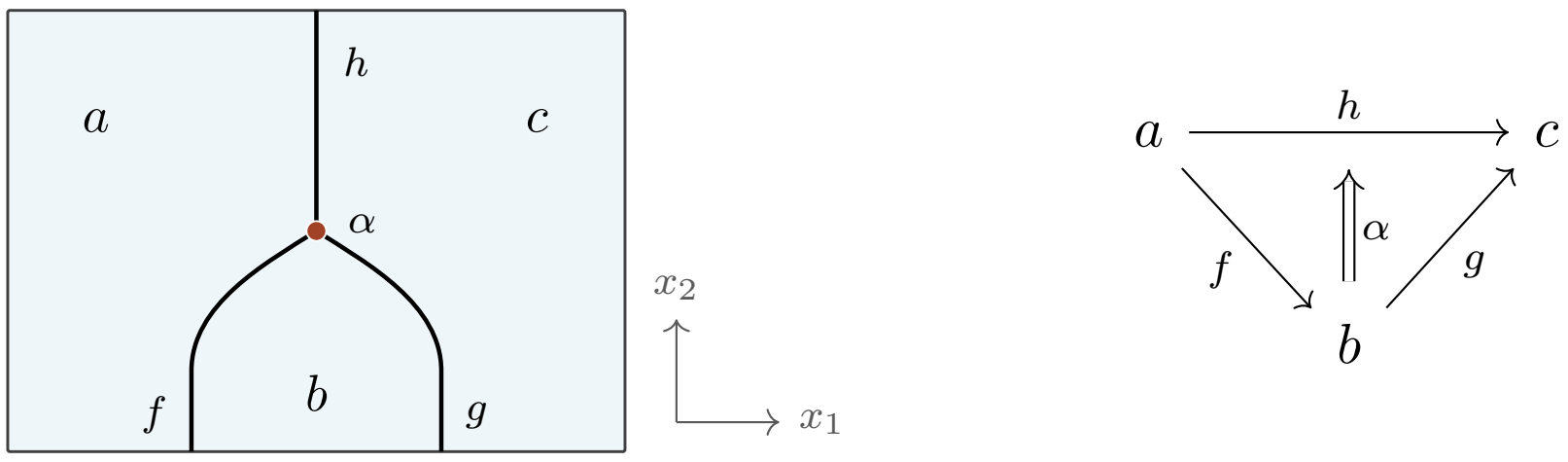

  \centering
  \dg{1}{166.1025pt}{43.10411pt}{43.10411pt}
  \qquad\qquad
  \dg{2}{91.69305pt}{29.55684pt}{29.55682pt}
  \caption{A compact pasting diagram in $\FlagR{2}$ (left) and the $2$-cell $\alpha\colon g\circ f\Rightarrow h$ that it draws (right).
    Regions carry objects, arcs carry $1$-cells, and the vertex carries the $2$-cell.
    Across an arc, $x_1$ runs from source to target; across the vertex, $x_2$ does.}
  \label{fig:intro-two-cell}
\end{figure}

\begin{table}[tbp]
\centering
\small
\SetArrayStretch{1.2}
\begin{tabular}{@{}l>{\raggedright\arraybackslash}p{0.33\textwidth}>{\raggedright\arraybackslash}p{0.3\textwidth}@{}}
\hline
\rule{0pt}{2.4ex}\textbf{Structure} & \textbf{Shapes of its operations} & \textbf{Drawn as}\\[.2em]
\hline
\rule{0pt}{3.2ex}category & $\Delta$: ordinals, endpoint-preserving maps and interval inclusions & configurations of points on $\R$, $\PastR[+]{1}\simeq\Delta$\\[.3em]
$\mathbb E_n$-algebra & the spaces $\Conf_k(\R^n)$, $k\geq0$ & configurations of points in $\R^n$\\[.3em]
$(\infty,n)$-category & $\Mol_n^+$: molecules, active maps and occurrences & pasting diagrams in $\R^n$, $\PastR[+]{n}\simeq\Mol_n^+$\\[.2em]
\hline
\end{tabular}
\caption{Three structures, the shapes of the operations they generate, and their pictures. The last row is Theorem~A; for $n=1$ it is the first row (\lk{corollary.20.1.10}{Corollary\nobreakspace 20.1.10\null }), and for $n\geq2$ its point diagrams are the second row with the labels of the points forgotten (Theorem~C).}
\label{tab:intro-three-structures}
\end{table}

Theorem~A identifies the structure generated by composition in $(\infty,n)$-categories with a space of pictures (\lk{table.0.1}{Table\nobreakspace I.1\null }).
Three themes frame the monograph.
\begin{enumerate}[label=\textup{(\arabic*)}]
  \item \emph{The shapes are canonical.}
    Molecules have three equivalent definitions: as the shapes of the cells of free $(\infty,n)$-categories, as the cells of the free $(\infty,n)$-category on the terminal computad, and as the closure of atoms and identities under composition (Theorem~B).
    A computad is a system of generating cells, each attached along composites of earlier ones; once this is allowed, composition dictates the shapes.
  \item \emph{Higher categories are geometric.}
    The $(\infty,n)$-categories are the presheaves of spaces on $\PastR[+]{n}$ that satisfy excision along transverse cuts and univalence (Theorem~D).
    The generators of a diagram are its strata, and the computads over it are its constructible sheaves (Theorem~E).
    The Gray tensor product is a product of diagrams, tilted (Theorem~I).
  \item \emph{Homotopy makes the shapes possible.}
    When two cells trade places by the Eckmann--Hilton argument, a strict $n$-category forgets how they did it, and for this reason polygraphs, the strict computads, have no category of shapes from dimension~$3$ on.
    Pasting diagrams remember the exchange as a path, and computads become the presheaves on a category of atoms (\lk{theorem.3.3.12}{Theorem\nobreakspace 3.3.12\null }).
    For $n\geq2$, two points in $\R^n$ can trade places, so the composite of two $n$-cells with identity boundary has a whole space of symmetries, $\Omega\R P^{n-1}$, and $\Mol_n$ is not a $(1,1)$-category for $n\geq3$ (Theorem~C).
    These symmetries decide which presentations are strict (Theorem~F).
    The topology of the strata decides where Segalification takes one step (Theorem~G), and erasing strata computes univalent completion (Theorem~H).
\end{enumerate}

\section*{Comparison with Lawvere theories}
\label{sec:intro-generated}

A structure is more than the operations and axioms chosen to present it: it is everything they generate.
Lawvere made this precise for algebra \cite{Law63}.
The \emph{Lawvere theory} of groups does not single out a product, a unit and an inverse.
It contains every word in $k$ letters and their inverses, for every $k$, and a group is a product-preserving functor out of it.
Nothing is chosen, and nothing is left out.
We want the same for $(\infty,n)$-categories.

What gets generated depends on where the operations live (\lk{table.0.2}{Table\nobreakspace I.2\null }).
A monoid in a monoidal category generates the augmented simplex category $\Delta_a$ \cite[{\S VII.5}]{ML78}: a map of finite ordinals $\mathbf k\to\mathbf l$ multiplies $k$ factors down to $l$, in order, inserting units where nothing lands.
In a symmetric monoidal category, operations may also permute their inputs; in a category with finite products, they may also copy and discard them.

Defining an algebra inside a context is a priori circular.
A monoid can only be defined inside a monoidal category, and a monoidal category is itself an algebra: a monoid in categories for the cartesian product.
Baez and Dolan called this the \emph{microcosm principle} \cite{BD98}.
The circle is broken by finite products, which sets, spaces and $\infty$-categories have as a property rather than as a structure.
Lawvere theories therefore come first, and the other contexts are algebras for Lawvere theories: symmetric monoidal $\infty$-categories, for instance, are the commutative monoids in $\infty$-categories for the cartesian product.

\begin{table}[tbp]
\centering
\small
\SetArrayStretch{1.3}
\begin{tabular}{@{}llll@{}}
\hline
\rule{0pt}{2.6ex}\textbf{Context} & \textbf{an object} & \textbf{a monoid} & \textbf{a commutative monoid}\\[.2em]
\hline
\rule{0pt}{3ex}monoidal & $\mathbb N$ & $\Delta_a$ & \\
symmetric monoidal & $\mathrm{FinSet}^{\simeq}$ & $\mathrm{Disk}^{\mathrm{fr}}_1$ & $\mathrm{FinSet}$\\
cartesian & $\mathrm{FinSet}^{\mathrm{op}}$ & $\mathrm{FreeMon}^{\mathrm{op}}$ & $\mathrm{Corr}^{\simeq}(\mathrm{FinSet})$\\[.2em]
\hline
\end{tabular}
\caption{What one object, one monoid and one commutative monoid generate, depending on where they live. Moving down, operations may also permute their inputs, and then copy and discard them. Here $\mathrm{Disk}^{\mathrm{fr}}_1$ is the category of framed $1$-disks \cite{AF15}, $\mathrm{FreeMon}$ that of finitely generated free monoids, and $\mathrm{Corr}^{\simeq}(\mathrm{FinSet})$ that of correspondences of finite sets.}
\label{tab:intro-generated-structures}
\end{table}

In homotopy theory, what is generated is a space, and coherence is its topology.
The space $\mathbb E_n(k)\simeq\Conf_k(\R^n)$ of $k$-ary operations of an $\mathbb E_n$-algebra is homotopy discrete, equivalent to the set $\fS_k$ of orderings, for $n=1$; an Eilenberg--MacLane space of the pure braid group for $n=2$; and contractible in the limit $n\to\infty$.
Defining $\mathbb E_n$-algebras as $\mathbb E_1$-algebras in $\mathbb E_{n-1}$-algebras is correct by the additivity theorem of Dunn \cite{Dun88}, Fiedorowicz and Vogt \cite{FV15}, and Lurie \cite[{Theorem~5.1.2.2, p.~768}]{Lur17}, but the iterated definition hides the configuration spaces, which are the shape of the structure.

The free algebra shows everything that is generated, as a moduli space.
For an operad $\cO$, the free $\cO$-algebra on a space $E$ is $\coprod_k\cO(k)\times_{\fS_k}E^k$: an element is an operation together with a labelling of its inputs, up to the symmetries of the operation.
At $E=\ast$, this is the space $\coprod_k\cO(k)/\fS_k$ of unlabelled operations; for $\mathbb E_n$ it is the unordered configuration space $\operatorname{UConf}(\R^n)=\coprod_{k\geq0}\Conf_k(\R^n)/\fS_k$.

Categories are harder.
Composition is defined only on composable pairs, so the axioms of a category use pullbacks rather than products.
A category is recovered from its nerve, the presheaf $NC$ on $\Delta$ with $N_mC\cong N_1C\times_{N_0C}\cdots\times_{N_0C}N_1C$ \cite[{Proposition~4.1}]{Gro61}, \cite{Seg68}, and imposing this Segal condition up to homotopy, together with a completeness condition, gives Rezk's complete Segal spaces, a model of $(\infty,1)$-categories \cite{Rez00}.
Lawvere's idea still applies, with all finite limits in place of finite products \cite{GU71}, but it now fails us twice.
The theory is enormous: it contains every free $(\infty,n)$-category on finitely many generators, and more.
It is also circular again, since writing it down requires knowing what a free $(\infty,n)$-category is.

So there are two demands, and they pull in opposite directions.
\begin{enumerate}[label=\textup{(\arabic*)}]
  \item \emph{Avoid the circle.}
    One can choose a small family of shapes, such as $\Delta^{\times n}$, $\Theta_n$ or cubes, and define an $(\infty,n)$-category as a presheaf on them with Segal conditions.
    This works, but the shapes are a choice, and most composites are not among them.
  \item \emph{Keep everything.}
    One can take all the ways of composing.
    This is canonical, but it seems to presuppose the $(\infty,n)$-categories in which one composes, and nobody hands us a list.
\end{enumerate}
In dimension~$1$ there is no conflict, because $\Delta$ meets both demands.
Its objects are all the ways of composing arrows: $[m]$ is a chain of $m$ arrows, and the maps of $\Delta$ compose arrows, insert identities and select subchains.
At the same time $\Delta$ is the category of points on a line, which one can draw without knowing what a category is.
This monograph does the same in every dimension.

On the side of algebra, \emph{molecules} are all the ways of composing in $(\infty,n)$-categories, and Theorem~B describes them in the three ways in which Lawvere's picture describes an algebraic theory:
\begin{enumerate}[label=\textup{(\alph*)}]
  \item as free objects: the free $(\infty,n)$-categories that receive an active $n$-cell, as a Lawvere theory consists of the finitely generated free algebras;
  \item as operations: the cells of the free $(\infty,n)$-category on the terminal computad, as the $k$-ary operations of a Lawvere theory are the elements of the free algebra on $k$ generators;
  \item by a presentation: the closure of atoms and identities under composition.
\end{enumerate}
In dimension~$1$, the free categories that receive an active arrow are the ordinals $[m]$, and the three descriptions give the endpoint-preserving maps of $\Delta$ (\lk{corollary.7.3.17}{Corollary\nobreakspace 7.3.17\null }).

Cells of free $(\infty,n)$-categories obey the formula for free algebras over an operad, with molecules as operations (Theorem~C): for every $n$-computad $X$,
\[
  \Map(c_n,\Free X)\;\simeq\;\coprod_{[P]\in\pi_0\Mol_n^{\simeq}}X(P)_{h\Aut_{\Mol_n}(P)},
\]
where $X(P)$ is the space of labellings of the generators of $P$ in $X$ (\lk{proposition.3.1.19}{Proposition\nobreakspace 3.1.19\null }).
At the terminal computad, every $X(P)$ is a point, and the formula becomes
\[
  \Map(c_n,\Univ{n})\;\simeq\;\Mol_n^{\simeq}\;\simeq\;\PastR{n}_0,
\]
where $\Univ{n}$ is the free $(\infty,n)$-category on the terminal computad (\lk{corollary.9.2.15}{Corollary\nobreakspace 9.2.15\null }, \lk{theorem.15.4.2}{Theorem\nobreakspace 15.4.2\null }).
This is the sense of the word \emph{moduli} in our title.
The space $\PastR{n}_0$ of compact pasting diagrams, whose points are diagrams and whose paths are deformations, is the moduli space of unlabelled composites, as $\operatorname{UConf}(\R^n)$ is the free $\mathbb E_n$-algebra on a point.
Its higher simplices record substitutions of composites into composites, and those of $\PastR[+]{n}$ also record subdiagrams.

On their own, these definitions of molecules are circular in the same way as the definition of a monoid, because they use $(\infty,n)$-categories.
Theorem~A breaks the circle, as finite products do for Lawvere theories.
The simplicial spaces $\PastR{n}$ and $\PastR[+]{n}$ are built from piecewise-linear topology alone, and by Theorem~D the $(\infty,n)$-categories are the presheaves of spaces on $\PastR[+]{n}$ that satisfy excision along transverse cuts and univalence.
Both demands are met: the shapes are everything that composition generates, and yet they can be drawn before knowing what an $(\infty,n)$-category is.

\section*{How higher categories have been defined}
\label{sec:intro-history}

Higher categories have been defined in three styles: by operations and axioms, by presentations and pasting, and by shapes and nerves.
Molecules turn out to have a definition in each style (Theorem~B).
Geometric pictures accompanied all three, and for strict or low-dimensional structures they were proved to compute.

\subsection*{Operations and axioms}
\label{subsec:intro-history}

Strict $n$-categories compose cells along common boundaries, associatively, unitally and with strict interchange.
Weakening these laws produced Bénabou's bicategories \cite{Bén67} and the tricategories of Gordon, Power and Street, who proved that every tricategory is triequivalent to a Gray-category \cite{GPS95}.
The coherence axioms grow quickly with the dimension: the pentagon equation of a bicategory becomes, in a tricategory, an invertible modification subject to axioms of its own.
Strictness cannot be recovered in general.
By the Eckmann--Hilton argument, the free strict $n$-category on one $n$-cell with identity boundary is commutative: two such cells can be moved around each other, and strict interchange makes the exchange an identity.
Simpson showed that strict $3$-groupoids do not model the homotopy $3$-type of $S^2$ \cite{Sim98}.
In pasting diagrams, the exchange is the half-turn of two points in \lk{figure.0.4}{Figure\nobreakspace I.4\null }, a loop that does not contract in the moduli space.
Algebraic definitions in every dimension came from operads: Batanin's globular operads \cite{Bat98}, among the definitions surveyed by Leinster \cite{Lei02}.
Batanin later proposed locally constant $n$-operads as the higher analogue of braided operads \cite{Bat10}.

\subsection*{Presentations and pasting}

Street's computads present $2$-categories by generating cells attached along composites of earlier ones \cite{Str76}, and Burroni's polygraphs do so in every dimension \cite{Bur93}.
We write \emph{polygraph} for the strict notion and \emph{computad} for the one in $(\infty,n)$-categories.
One would like a polygraph to be a presheaf: a set of generators for each shape of boundary, glued along faces.
For strict $n$-categories this fails from dimension~$3$ on \cite[{Lemma, Theorem, and following Remark}]{MZ08}, and the reason is the Eckmann--Hilton argument again.
It exchanges two cells and forgets how, so a composite of two cells no longer knows which is which, and a generator attached along it has no well-defined faces.
Henry showed that the problem disappears if units are kept out of the boundaries \cite{Hen19}.
Homotopy removes it altogether.
In $(\infty,n)$-categories the exchange is a path, nothing is forgotten, and all computads are presheaves of spaces on the atoms (\lk{theorem.3.3.12}{Theorem\nobreakspace 3.3.12\null }):
\[
  \Cpd_n\;\simeq\;\PSh(\Atom_n)\qquad\text{for every }n\geq0.
\]
Even a reader who cares only about pasting has a reason to leave the strict world: outside it, the shapes of cells exist.

Pasting theorems say when a diagram of cells has a unique composite: Johnson proved one for his pasting schemes, in every dimension \cite{Joh89}, and Power for planar shapes \cite{Pow90} and then in dimension~$n$ \cite{Pow91}.
Combinatorial pasting theory then built shapes whose cells compose uniquely: Street's orientals \cite{Str87} and parity complexes \cite{Str91}, Steiner's directed complexes \cite{Ste93}, \cite{Ste04}, and Hadzihasanovic's regular directed complexes \cite{Had24}.
Forest found that parity complexes and pasting schemes do not always give free categories, and introduced torsion-free complexes, which do \cite{For22}.
Columbus proved an $(\infty,2)$-categorical pasting theorem \cite[{Theorem~D}]{Col18}; Hackney, Ozornova, Riehl and Rovelli proved that the free strict $2$-category on a pasting scheme is also its free $(\infty,2)$-category \cite{HORR22}, and Campion states the same for torsion-free complexes in every dimension \cite[{Theorem~5.11}]{Cam23c}.
Theorem~F shows that a presentation generates a strict $n$-category without nontrivial invertible cells exactly when its generators form sets and the shapes it labels are rigid.

\subsection*{Shapes and nerves}
\label{sec:intro-shapes}

A category is determined by its nerve, a presheaf on $\Delta$ that satisfies the Segal condition \cite[{Proposition~4.1}]{Gro61}, \cite{Seg68}.
Quasi-categories, introduced by Boardman and Vogt as weak Kan complexes \cite{BV73} and developed by Joyal \cite{Joy02} and Lurie \cite{Lur09}, and Rezk's complete Segal spaces \cite{Rez00} satisfy this condition up to homotopy.
In higher dimensions, Tamsamani and Simpson iterated the Segal condition over $\Delta^{\times n}$ \cite{Tam99}, \cite{Sim11}, as do Barwick's $n$-fold complete Segal spaces, treated in \cite{BSP21}; Rezk's complete $\Theta_n$-spaces use Joyal's category $\Theta_n$ of globular sums \cite{Rez10}, \cite{Ber07}; Verity proved Street's form of the conjecture of Roberts that complicial sets model strict $\omega$-categories \cite{Ver04}, and introduced weak complicial sets for the weak ones \cite{Ver08}; and Campion, Kapulkin and Maehara gave a cubical model \cite{CKM25}.
Each model chooses its shapes.
Toën for $n=1$ \cite{Toë05}, and Barwick and Schommer-Pries for every $n$ \cite{BSP21}, characterized the theory by axioms and proved that its space of automorphisms is $(\Z/2)^n$; Bergner and Rezk \cite{BR13}, \cite{BR20}, and Haugseng \cite{Hau17}, compared the models directly.
Unicity says that the models agree; it singles out no shape category.

The nerve theorems explain where shapes come from.
Berger proved that strict $n$-categories are the presheaves on $\Theta_n$ that satisfy a Segal condition \cite{Ber02}, and Weber and Berger, Melliès and Weber found the reason: $\Theta_n$ consists of the free strict $n$-categories on the arities of the free-category monad, the theory of all its operations in Lawvere's sense \cite{Web07}, \cite{BMW12}.
What a theory contains depends on what one is allowed to compose.
In a globular set, the source and the target of a cell are single cells, and from these composition generates $\Theta_n$.
The choice lies in the globular sets.
This is enough to present strict $n$-categories and, with spaces in place of sets, $(\infty,n)$-categories.
But $\Theta_n$ is not everything that composition generates in an $(\infty,n)$-category.
Its shapes are globes glued end to end, whereas the cells that one meets in practice are attached along composites of other cells, and their composites can have symmetries, sometimes a whole space of them (Theorem~C).
Molecules are all of these shapes, and their Segal presheaves are the algebras of the free $(\infty,n)$-category monad on computads (Theorem~D).

\subsection*{Geometric pictures}

Joyal and Street proved that progressive planar diagrams, up to deformation, form the free monoidal category on their labels \cite{JS91}, and surface diagrams compute in Gray-categories with duals \cite{BMS24}.
Theorem~C is the theorem of Joyal and Street in every dimension, with the deformations kept as part of the answer.
Baez and Dolan conjectured that $k$-tuply monoidal $n$-categories stabilize, the Eckmann--Hilton argument in higher form, and that framed tangles and bordisms form free higher categories with duals \cite{BD95}; the cobordism hypothesis relates framings to full dualizability \cite[{Theorem~1.4.9}]{Lur08}.
Pasting diagrams lie on the other side of this correspondence: the coordinate flag excludes cups and caps, so pasting diagrams draw composition without duals.
Ayala, Francis and Rozenblyum proposed describing $(\infty,1)$-categories as sheaves on stratified spaces \cite{AFR18b} and integrating $(\infty,n)$-categories over framed manifolds \cite{AFR18a}.
In every dimension, Dorn's associative $n$-categories \cite{Dor18}, the proof assistant of Reutter and Vicary \cite{RV19}, and the manifold diagrams of Dorn and Douglas \cite{DD21}, \cite{DD22} and Heidemann \cite{Hei23}, \cite{Hei24} draw diagrams in $\R^n$ with the projections of a coordinate flag; we compare these programmes with ours before the outline of the monograph.

Theorem~A joins the three routes.
The shapes of composites come from operations, from presentations and from nerves, always the same ones (Theorem~B), and in every dimension the pictures compute them, symmetries included.

\section*{Pasting diagrams and molecules}
\label{sec:intro-definitions}

\subsection*{Pasting diagrams}

Fix the coordinate flag of $\R^n$: for $0\leq d\leq n$, write $\last_d\colon\R^n\to\R^d$ for the projection onto the last $d$ coordinates.
We write $\FlagR{n}$ for $\R^n$ equipped with this flag, and call its partitions \emph{flagged-stratified}; the flagged $(\infty,n)$-categories of Ayala and Francis in Theorem~D are unrelated to it.
A \emph{compact pasting diagram} (\lk{definition.13.6.2}{Definition\nobreakspace 13.6.2\null }) is a partition $Y$ of $\R^n$ into connected sets, its \emph{strata}, such that:
\begin{enumerate}[label=\textup{(\arabic*)}]
  \item some triangulation of $\R^n$ makes every stratum a union of open simplices;
  \item for every $0\leq d\leq n$, the union $Y^{\geq d}$ of the strata of dimension at least $d$ is open in $\R^n$ and locally a product over $\last_d$: every point of $Y^{\geq d}$ has a neighbourhood $O\subseteq Y^{\geq d}$ and a PL homeomorphism $V\times F\cong O$ over $\last_d$, with $V\subseteq\R^d$ open, carrying the strata of $O$ onto the products $V\times F_q$ for a triangulated partition $\{F_q\}_q$ of $F$;
  \item there is $R>0$ such that, for every $1\leq i\leq n$, $Y$ is invariant under translation along $x_i$ on $\{x_i>R\}$ and on $\{x_i<-R\}$.
\end{enumerate}
For $d=n-k$, condition~(2) makes every stratum of codimension $k$ locally the graph of a PL map over the last $n-k$ coordinates (\lk{remark.13.7.6}{Remark\nobreakspace 13.7.6\null }), and the coordinate $x_k$ runs from source to target across it.
Regions carry objects, strata of codimension $k$ carry generating $k$-cells, and points carry generating $n$-cells: categorical dimension is spatial codimension.
The graph condition excludes the cups and caps that draw dualities in string diagrams, so pasting diagrams presuppose no duals.
The word \emph{compact} refers to condition~(3).

Pasting diagrams move in two ways (\lk{figure.0.2}{Figure\nobreakspace I.2\null }).
A \emph{deformation} is a family of diagrams over a simplex $\Delta^p$ satisfying~(1)--(3) relative to the parameter.
A \emph{directed arrow} $Y_0\to Y_1$ is a PL partition of $\R^n\times[0,1]$ with fibre $Y_0$ at $t=0$ and fibre $Y_1$ at $t=1$ that satisfies~(1)--(3) relative to $t$ on $\{t>0\}$; across $t=0$ only the \emph{frontier condition} is imposed, that the closure of each stratum is a union of strata.
As $t$ becomes positive, a stratum may therefore split into several or vanish.
Read backwards, as $t\to0^+$, a functor out of the shape $Y_1$ restricts to the shape $Y_0$: strata that coalesce are composed, and strata that vanish give identities.
In an \emph{escaping} family, strata may also recede to infinity as $t\to0^+$, and the restriction forgets them.
Families over products $\DSt{k}\times\Delta^p$ of a directed $k$-simplex and a deformation simplex form two simplicial spaces (\lk{definition.13.9.5}{Definition\nobreakspace 13.9.5\null }),
\[
  \PastR{n}\ \text{(compact families)},
  \qquad
  \PastR[+]{n}\ \text{(escaping families)}.
\]
No conical charts are imposed: piecewise linearity and the frontier condition force them (\lk{theorem.13.4.41}{Theorem\nobreakspace 13.4.41\null }).

On the line $\FlagR{1}$, a compact diagram is a configuration of $m$ points, which cuts $\R$ into $m+1$ intervals and represents $[m]$.
Compact families recover the active maps of $\Delta$, and escaping families recover all of $\Delta$ (\lk{example.16.1.8}{Example\nobreakspace 16.1.8\null }, \lk{corollary.20.1.10}{Corollary\nobreakspace 20.1.10\null }):
\[
  \PastR{1}\simeq\Delta^{\Act},
  \qquad
  \PastR[+]{1}\simeq\Delta.
\]
In $\FlagR{3}$, the same geometry governs higher cells (\lk{figure.0.3}{Figure\nobreakspace I.3\null }).
The plane $\{x_1=0\}$, the line $\{x_1=x_2=0\}$ and $m$ points on that line draw a composable string of $m$ $3$-cells between $m+1$ parallel $2$-cells; for $m=1$, this is the geometric $3$-globe $\GlobeR{3}{3}$ up to translation (\lk{proposition.16.1.12}{Proposition\nobreakspace 16.1.12\null }).
Restriction along the splitting of one point into two composes two $3$-cells, and restriction along an arrow whose third point escapes to $+\infty$ as $t\to0^+$ selects the lower two $3$-cells.

\begin{figure}[tbp]
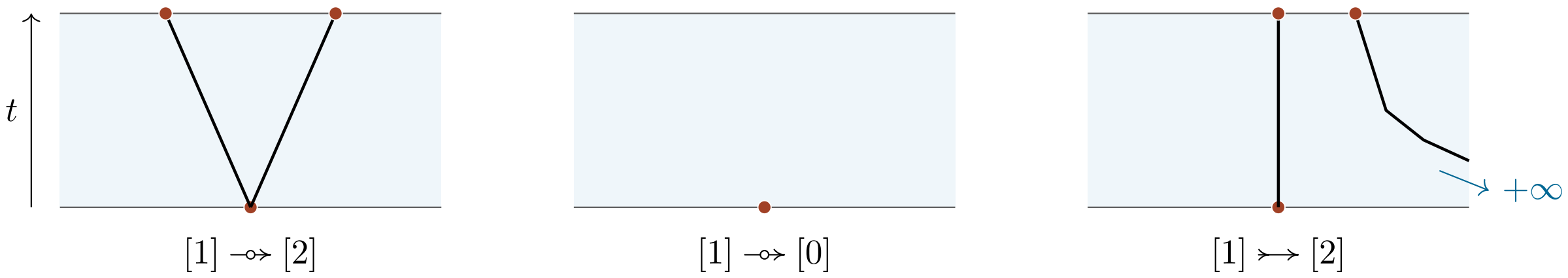

  \centering
  \dg{3}{456.06543pt}{80.15852pt}{0.0pt}
  \caption{Three directed arrows on $\FlagR{1}$, drawn from $t=0$ (bottom) to $t=1$ (top): splitting, deletion, and escape to $+\infty$ as $t\to0^+$.
    Restriction of functors along them performs composition, identity insertion, and restriction to a subinterval.}
  \label{fig:intro-line}
\end{figure}

\begin{figure}[tbp]
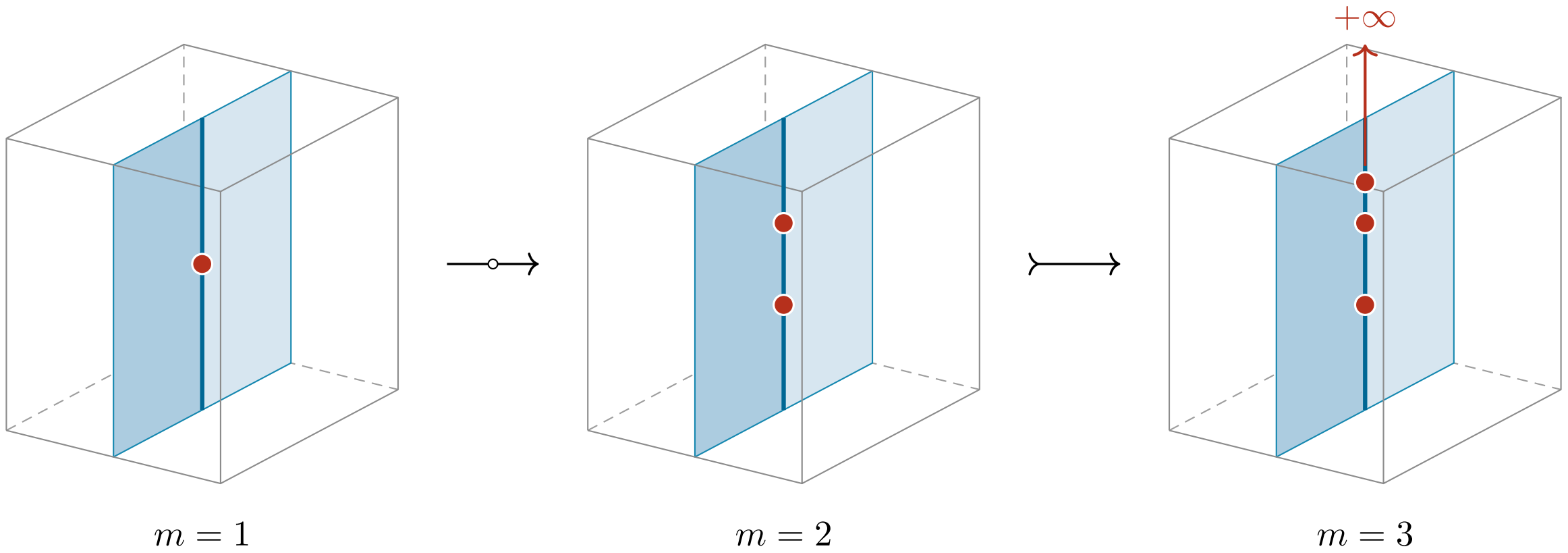

  \centering
  \dg{4}{434.01968pt}{157.60226pt}{0.0pt}
  \caption{An active arrow followed by an inert arrow in $\PastR[+]{3}$.
    The wireframes delimit the viewing box; restricting a functor from right to left selects the lower two $3$-cells and then composes them.}
  \label{fig:intro-three}
\end{figure}

\subsection*{Molecules}
\label{sec:intro-molecules}

Write $\Catn{n}$ for the $\infty$-category of $(\infty,n)$-categories and $c_k$ for the $k$-globe.
A functor is \emph{inert} if it is right orthogonal to the units $\walkingid\colon c_k\to c_{k-1}$ ($1\leq k\leq n$) and to the binary compositions $\nabla_{i,k}\colon c_k\to c_k\amalg_{c_i}c_k$ ($0\leq i<k\leq n$), and \emph{active} if it is left orthogonal to every inert functor (\lk{definition.1.2.11}{Definition\nobreakspace 1.2.11\null }).
The pair $(\Act,\Inert)$ is an orthogonal factorization system on $\Catn{n}$, which restricts on $\Delta$ to the endpoint-preserving maps and the interval inclusions (\lk{proposition.1.2.15}{Proposition\nobreakspace 1.2.15\null }, \lk{proposition.1.3.9}{Proposition\nobreakspace 1.3.9\null }).
An \emph{$n$-computad} $X$ attaches a space, not just a set, $\Gen_k(X)$ of generating $k$-cells along their boundaries, one dimension at a time, and generates a free $(\infty,n)$-category $\Free X$ (\lk{definition.2.1.2}{Definition\nobreakspace 2.1.2\null }).
Every $n$-cell $f\colon c_n\to\Free X$ factors, uniquely up to contractible choice, as
\[
  c_n\xactto{p}P\xinertto{\Free(h)}\Free X,
  \qquad
  h\colon\Gen(P)\longrightarrow X,
\]
with $P$ free: an active functor followed by a labelling $h$ of the generators of $P$ in $X$ (\lk{proposition.3.1.19}{Proposition\nobreakspace 3.1.19\null }).

The free-category functor $\Free\colon\Cpd_n\to\Catn{n}$ has a right adjoint $U_n$ (\lk{proposition.2.7.2}{Proposition\nobreakspace 2.7.2\null }), and $\Univ{n}=\Free U_n(\{\bullet\})$ is the free $(\infty,n)$-category on the terminal computad (\lk{definition.2.7.4}{Definition\nobreakspace 2.7.4\null }).
A \emph{profile} is an active functor $\partial c_n\actto B$ with $B$ free, and its \emph{atom} adjoins to $B$ one generating $n$-cell with this boundary (\lk{definition.3.3.1}{Definition\nobreakspace 3.3.1\null }); the \emph{identity extension} of an active functor $c_{n-1}\actto Q$ is its composite with the unit $\walkingid\colon c_n\to c_{n-1}$.

\begin{introresult}{Definition--Theorem B (Molecules)}
  Let $n\geq0$.
  The following $\infty$-categories are equivalent:
  \begin{enumerate}[label=\textup{(\alph*)}]
    \item \emph{shapes of cells:} the full subcategory of $(\Catn{n})_{c_n/}$ spanned by the active functors $c_n\actto P$ with $P$ free;
    \item \emph{cells of the terminal computad:} the $\infty$-category whose complete Segal space is $[k]\mapsto\Map\bigl(c_n,(\Free U_n)^{k+1}(\{\bullet\})\bigr)$, the $n$-cells of the free-category resolution of the terminal computad; its space of objects is the space $\Map(c_n,\Univ{n})$ of $n$-cells of $\Univ{n}$;
    \item \emph{generation by atoms:} for $n\geq1$, the smallest full subcategory of $(\Catn{n})_{c_n/}$ that contains the atoms and the identity extensions of $(n-1)$-molecules and is closed under the binary compositions $\circ_i$, $0\leq i<n$.
  \end{enumerate}
  This $\infty$-category is the $\infty$-category $\Mol_n$ of \emph{$n$-molecules}.
  \hfill(\lk{definition.3.1.1}{Definition\nobreakspace 3.1.1\null }, \lk{corollary.9.2.15}{Corollary\nobreakspace 9.2.15\null }, \lk{theorem.3.3.7}{Theorem\nobreakspace 3.3.7\null })
\end{introresult}

The three definitions describe one structure from three sides.
Definition~(a) reads molecules off the cells of free $(\infty,n)$-categories: a molecule is the support of a cell, and the cells of $\Free X$ are the molecules labelled in $X$.
Definition~(b) is everything that composition generates: it uses nothing but the free-category adjunction and the terminal computad, whose free $(\infty,n)$-category has one $n$-cell for every way of composing, and its simplicial structure records how composites substitute into composites.
Definition~(c) is the presentation by operations and axioms: atoms and identities, closed under composition.
Part~I takes~(a) as the definition and proves the equivalence with~(c) in Chapter~3 and with~(b) in Chapter~9.

The morphisms of $\Mol_n$ are functors under $c_n$; they substitute composites into composites.
Subdiagrams are not functors: for $n\geq2$, the \emph{walking scalar $n$-cell} $\mathsf b_n$, drawn as a single point in $\R^n$, has one generating $n$-cell $e$, whose boundary is an identity, and the cell $e\circ_0e$ uses $e$ twice and is no subdiagram of $\mathsf b_n$ (\lk{lemma.7.1.48}{Lemma\nobreakspace 7.1.48\null }).
An \emph{occurrence} of a molecule $P$ in a molecule $Q$ is instead a substitution: an inert inclusion $A\inertto S$ of an atom $A$ into a molecule $S$, an active morphism $A\actto P$ that identifies the boundaries, and an identification $S\amalg_AP\simeq Q$ (\lk{definition.7.1.21}{Definition\nobreakspace 7.1.21\null }).
Adjoining occurrences as inert morphisms enlarges $\Mol_n$ to a complete Segal space $\Mol_n^+$ with an orthogonal factorization system $(\Act,\Inert)$ whose active part is $\Mol_n$ (\lk{theorem.7.1.41}{Theorem\nobreakspace 7.1.41\null }).
It contains Joyal's category $\Theta_n$ as the full subcategory of globular sums (\lk{proposition.7.3.15}{Proposition\nobreakspace 7.3.15\null }), and $\Mol_1^+\simeq\Delta$.

The bare $\infty$-category $\Mol_n^+$ carries no hidden data.
Its terminal object is the point $c_0$; a morphism $f$ is active if and only if, for every morphism $g$ composable with $f$, the composite $g\circ f$ factors through $c_0$ only when $g$ does; and the inert morphisms are those right orthogonal to the active ones (\lk{proposition.23.1.16}{Proposition\nobreakspace 23.1.16\null }).
The globes, the atoms and $\Theta_n$ are then characterized by their inert subobjects (\lk{proposition.23.1.20}{Proposition\nobreakspace 23.1.20\null }).
The automorphisms of $\Mol_n^+$, of $\Mol_n$ and of the two spaces of pasting diagrams form the group $(\Z/2)^n$, generated by the cell reversals on the algebraic side and by the coordinate reflections on the geometric side (\lk{theorem.23.2.15}{Theorem\nobreakspace 23.2.15\null }, \lk{theorem.23.3.22}{Theorem\nobreakspace 23.3.22\null }).
By the Unicity Theorem of Barwick and Schommer-Pries, the space of theories of $(\infty,n)$-categories is $B(\Z/2)^n$ \cite[{Unicity Theorem}]{BSP21}; the symmetries of the moduli space are those of the theory that it presents, and the extension of $\mol$ from compact to escaping diagrams is unique up to contractible choice (\lk{corollary.23.2.12}{Corollary\nobreakspace 23.2.12\null }).

\section*{Cells, configurations and braids}
\label{sec:intro-moduli}

Theorem~A matches every operation on molecules with a geometric operation.
A zoom along a collared box expands its interior to all of $\R^n$ while the exterior escapes to infinity, and it corresponds to an occurrence; for a compact diagram $Y$, the zooms into $Y$ form the space $\Occ(\mol Y)$ (\lk{corollary.19.7.3}{Corollary\nobreakspace 19.7.3\null }).
A splitting corresponds to a substitution.
\lk{table.0.3}{Table\nobreakspace I.3\null } collects the resulting dictionary.
In particular, string diagrams work in every dimension: a cell of a free $(\infty,n)$-category is a labelled picture, and two pictures draw the same cell when one deforms into the other.

\begin{introresult}{Theorem C (Cells are labelled pasting diagrams)}
  For every $n\geq0$ and every $n$-computad $X$,
  \[
    \Map(c_n,\Free X)\;\simeq\;\colim_{Y\in\PastR{n}_0}X(\mol Y)\;\simeq\;\coprod_{[P]\in\pi_0\Mol_n^{\simeq}}X(P)_{h\Aut_{\Mol_n}(P)}.
  \]
  For $n\geq2$, the diagrams whose strata have codimension $0$ or $n$ form a union of path components of $\PastR{n}_0$ equivalent to $\operatorname{UConf}(\R^n)$, and for every $n\geq1$ and every space $E$,
  \[
    \Map\bigl(c_n,\Bdeloop{n}\angles{E}\bigr)\;\simeq\;\coprod_{k\geq0}\Conf_k(\R^n)\mathop{\times}_{\fS_k}E^k,
  \]
  where $\Bdeloop{n}\angles{E}$ is the free $(\infty,n)$-category with one object and the space $E$ of generating $n$-cells.
  \hfill(\lk{proposition.16.2.1}{Proposition\nobreakspace 16.2.1\null }, \lk{proposition.21.1.11}{Proposition\nobreakspace 21.1.11\null }, \lk{theorem.21.1.12}{Theorem\nobreakspace 21.1.12\null })
\end{introresult}

Under $n$-fold delooping, $\Bdeloop{n}\angles{E}$ corresponds to the free $\mathbb E_n$-algebra on $E$ \cite{GH15}, \cite{Hau15} (\lk{remark.21.1.14}{Remark\nobreakspace 21.1.14\null }), so Theorem~C recovers the configuration-space model of free $\mathbb E_n$-algebras on underlying spaces.
On directed morphisms, splitting a point into a cluster is the geometric form of an operadic composition, and letting exterior points escape restricts a configuration to a subconfiguration; we do not compare these arrows with the operad $\mathbb E_n$.

The bridge between configurations and arbitrary pasting shapes is the walking scalar $n$-cell $\mathsf b_n$, drawn as the origin in $\FlagR{n}$ (\lk{definition.3.6.2}{Definition\nobreakspace 3.6.2\null }).
Its generating $0$-cells form the space $\Gen_0(\mathsf b_n)\simeq S^{n-1}$, the punctured $\R^n$ up to homotopy: generators form spaces, and the strata of codimension $k$ of a diagram are the path components of the space of its generating $k$-cells (\lk{corollary.20.6.13}{Corollary\nobreakspace 20.6.13\null }).
The composites $\mathsf b_n^{\circ k}$ of $k$ copies of $\mathsf b_n$ are the $k$-point diagrams, and $B\!\Aut_{\Mol_n}(\mathsf b_n^{\circ k})\simeq\Conf_k(\R^n)/\fS_k$ (\lk{proposition.21.1.19}{Proposition\nobreakspace 21.1.19\null }).
Exchanging two points by a half-turn about their midpoint returns the drawing to itself, and in $\R^n$ no such loop contracts through two-point configurations (\lk{figure.0.4}{Figure\nobreakspace I.4\null }).
In the plane, $\Aut_{\Mol_2}(\mathsf b_2^{\circ k})$ is the braid group on $k$ strands.
For $n\geq3$, $\pi_{n-2}\Aut_{\Mol_n}(\mathsf b_n^{\circ 2})\cong\pi_{n-1}(\R P^{n-1})\cong\Z$, so $\Mol_n$ is not equivalent to a $(1,1)$-category (\lk{proposition.21.1.21}{Proposition\nobreakspace 21.1.21\null }, \lk{corollary.21.1.22}{Corollary\nobreakspace 21.1.22\null }).
For $n\geq5$, a single finite diagram has a moduli component equivalent to the space $L_0(\R P^2)$ of contractible free loops in $\R P^2$, which admits no finite-dimensional CW model (\lk{counterexample.21.2.9}{Counterexample\nobreakspace 21.2.9\null }).

\begin{figure}[tbp]
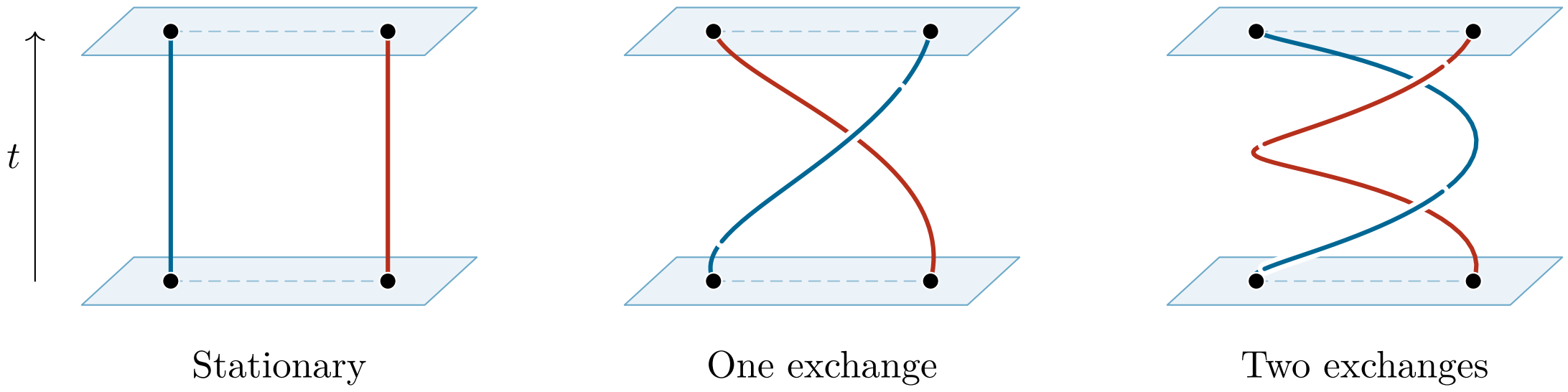

  \centering
  \dg{5}{411.64072pt}{102.72946pt}{0.0pt}
  \caption{Loops in $\PastR{2}_0$ at the two-point diagram $\mathsf b_2^{\circ2}$, with time running upwards. In $\R^n$ ($n\geq2$), the path component of this diagram has the homotopy type of $\R P^{n-1}$.}
  \label{fig:intro-braid}
\end{figure}

These homotopy types are forced.
At the terminal computad, the space of shapes of $n$-cells is the space of $n$-cells of one free $(\infty,n)$-category, $\Mol_n^{\simeq}\simeq\Map(c_n,\Univ{n})$.
For $n\geq2$ this space is not homotopy discrete, and for $n\geq3$ it is not a $1$-type.
Shape categories whose objects have no nontrivial automorphisms, such as $\Theta_n$, the Gray cubes and the molecules of regular directed complexes \cite{Had24}, cannot record these symmetries.
They still present every $(\infty,n)$-category; what they miss is the shape of some of its composites.
Theorem~F shows that every shape admitting a labelling in a gaunt free $(\infty,n)$-category has none.

\begin{table}[tbp]
\centering
\small
\SetArrayStretch{1.15}
\begin{tabular}{@{}ll>{\raggedright\arraybackslash}p{0.46\textwidth}@{}}
\hline
\rule{0pt}{2.4ex}\textbf{Algebra} & \textbf{Geometry} & \textbf{Meaning}\\[.2em]
\hline
\rule{0pt}{3.4ex}$(\walkingid^{n-j})^*c_j$ & $\GlobeR{j}{n}$ & $j$-globes; lexicographic sign of the first $j$ coordinates (\lk{proposition.16.1.12}{Proposition\nobreakspace 16.1.12\null })\\[.2em]
$\Mol_n$ & $\PastR{n}$ & molecules and active maps; compact diagrams and directed families (\lk{theorem.15.4.2}{Theorem\nobreakspace 15.4.2\null })\\[.2em]
$\Mol_n^+$ & $\PastR[+]{n}$ & occurrences; zooms (\lk{theorem.19.7.2}{Theorem\nobreakspace 19.7.2\null })\\[.2em]
$\Atom_n$ & $\AtomR{n}$ & atoms and inert inclusions; geometric atoms (\lk{theorem.20.2.5}{Theorem\nobreakspace 20.2.5\null })\\[.2em]
$\Theta_n$ & $\Theta(\FlagR{n})$ & globular sums; grid diagrams (\lk{theorem.20.1.7}{Theorem\nobreakspace 20.1.7\null })\\[.2em]
$\At$,\ $\walkingid^*$ & $\Cone$,\ $-\times\R$ & atom on a boundary profile; identity extension (\lk{proposition.16.1.5}{Proposition\nobreakspace 16.1.5\null }, \lk{proposition.16.1.11}{Proposition\nobreakspace 16.1.11\null })\\[.2em]
$\Gen_k$ & $\Sing(\Str_k)$ & generating $k$-cells; strata of codimension $k$ (\lk{corollary.20.6.13}{Corollary\nobreakspace 20.6.13\null })\\[.2em]
$(\Atom_n)_{/\Gen(-)}$ & $\Exit(\R^n,-)^{\op}$ & atomic windows; exit paths (\lk{theorem.20.6.12}{Theorem\nobreakspace 20.6.12\null })\\[.2em]
$(-)^{\opd{k}}$ & $r_k$ & $k$-cell reversal; $k$th coordinate reflection (\lk{theorem.23.2.15}{Theorem\nobreakspace 23.2.15\null })\\[.2em]
$\Mol_{n,\mathrm{pt}}^{\simeq}$ & $\operatorname{UConf}(\R^n)$ & composites of scalar $n$-cells; point diagrams, $n\geq2$ (\lk{proposition.21.1.11}{Proposition\nobreakspace 21.1.11\null })\\[.2em]
$\rho_n(A)\to\rho_n(X)$ & $\Cyl(A\to X)$ & localization at the strata that a spatial coarsening $A\to X$ erases (\lk{theorem.22.1.10}{Theorem\nobreakspace 22.1.10\null })\\[.2em]
$(\Mol_\omega^+,\otimes,c_0)$ & $(\PastR[+]{\omega},\otimes^{\mathrm{geo}},\GlobeR{0}{0})$ & Gray tensor product; sheared product of diagrams (\lk{theorem.25.7.2}{Theorem\nobreakspace 25.7.2\null })\\
\hline
\end{tabular}
\caption{The geometric--algebraic dictionary established in Parts~III and~IV.}
\label{tab:intro-dictionary}
\end{table}

\section*{Higher category theory on pasting diagrams}
\label{sec:intro-theory}

The remaining main theorems do higher category theory with pasting diagrams.
They define $(\infty,n)$-categories and read off generators as strata (Theorems~D and~E), say exactly when a presentation gives a strict $n$-category (Theorem~F), compute colimits (Theorems~G and~H), and build the Gray tensor product by tilting a product of pictures (Theorem~I).

\subsection*{The geometric definition of \texorpdfstring{$(\infty,n)$}{(infinity,n)}-categories}
\label{subsec:intro-nerve}

Composition in a pasting diagram is cutting.
Let $Y$ be a compact pasting diagram that is invariant under translation along $x_{i+1}$ on an open slab $\abs{x_{i+1}-c}<\varepsilon$, a \emph{strong transverse cut} (\lk{definition.19.8.1}{Definition\nobreakspace 19.8.1\null }).
Zooms extract the two overlapping halves $Y_-,Y_+$ and the slab $Y_0$ (\lk{figure.0.5}{Figure\nobreakspace I.5\null }\textup{(a)}), and $\mol$ identifies this cut with a binary composite $\mol Y\simeq\mol Y_+\circ_i\mol Y_-$; every binary composite arises in this way (\lk{lemma.19.8.9}{Lemma\nobreakspace 19.8.9\null }).
A presheaf of spaces $F$ on $\PastR[+]{n}$ is \emph{Segal} if every strong transverse cut induces an equivalence
\[
  F(Y)\;\xrightarrow{\;\simeq\;}\;F(Y_-)\mathop{\times}_{F(Y_0)}F(Y_+)
\]
(\lk{definition.20.1.16}{Definition\nobreakspace 20.1.16\null }), and \emph{univalent} if, for every $1\leq k\leq n$, the collapse of the geometric $k$-globe to the $(k-1)$-globe induces an equivalence of $F(\GlobeR{k-1}{n})$ onto the path components of invertible cells in $F(\GlobeR{k}{n})$.

\begin{figure}[tbp]
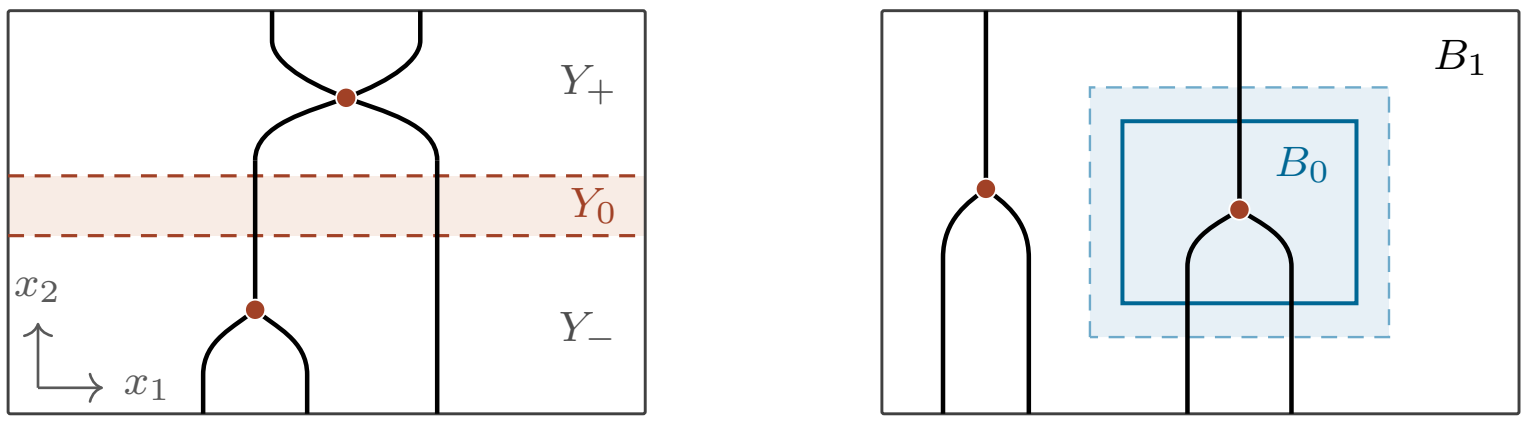

  \centering
  \dg{6}{136.54263pt}{38.3526pt}{59.11937pt}%
  \qquad
  \dg{7}{148.53922pt}{38.3526pt}{57.60756pt}
  \caption{The two basic geometric operations in $\FlagR{2}$: \textup{(a)} a strong transverse cut decomposes a diagram into two halves over an overlap slab $Y_0$; \textup{(b)} strictly nested collared boxes $B_0\boxin B_1$ isolate a subdiagram prior to zooming.}
  \label{fig:intro-cut-box}
\end{figure}

\begin{introresult}{Theorem D (Geometric Nerve Theorem)}
  For every $n\geq0$, restriction along $\Theta_n\simeq\Theta(\FlagR{n})\hookrightarrow\PastR[+]{n}$ induces equivalences
  \[
    \Seg(\PastR[+]{n})\;\xrightarrow{\;\simeq\;}\;\Seg(\Theta_n)\;\simeq\;\fCatn{n},
  \]
  under which $\Catn{n}$ is the full subcategory of univalent Segal presheaves.
  \hfill(\lk{theorem.20.1.18}{Theorem\nobreakspace 20.1.18\null }, \lk{theorem.5.3.28}{Theorem\nobreakspace 5.3.28\null }, \lk{corollary.20.1.21}{Corollary\nobreakspace 20.1.21\null })
\end{introresult}

An $(\infty,n)$-category can therefore be defined as a univalent Segal presheaf on $\PastR[+]{n}$, a definition that uses only pasting diagrams in $\R^n$, their deformations, splittings and zooms.
Heidemann formulated a nerve theorem of this kind for the trusses that cut up his manifold diagrams \cite[{nerve theorem for open trusses}]{Hei24}; here the shapes are the diagrams themselves, together with their deformations.
In Theorem~D, $\fCatn{n}$ is the $\infty$-category of flagged $(\infty,n)$-categories of Ayala and Francis \cite{AF18}, sequences $C_0\to\cdots\to C_n$ with $C_i\in\Catn{i}$ and $C_i\to C_j$ $i$-connective for $i\leq j$; the equivalence $\Seg(\Theta_n)\simeq\fCatn{n}$, compared in \cite{AF18} and \cite{Lou25}, is proved in \lk{theorem.5.3.28}{Theorem\nobreakspace 5.3.28\null } by induction on $n$.
Algebraically, the same Segal objects are the algebras for the free-category monad $\Tmon{n}=U_n\Free$ on computads (\lk{theorem.5.4.1}{Theorem\nobreakspace 5.4.1\null }, \lk{theorem.7.4.7}{Theorem\nobreakspace 7.4.7\null }):
\[
  \Alg_{\Tmon{n}}(\Cpd_n)\;\simeq\;\Seg(\underline{\Mol}_n)\;\simeq\;\Seg(\Mol_n^+)\;\simeq\;\Seg(\PastR[+]{n}),
\]
where $\underline{\Mol}_n\subseteq\Catn{n}$ is the full subcategory on the molecules.

Pasting diagrams also see the topology of a single shape.
An \emph{atomic window} into a diagram $Y$ is what one sees by zooming in on a point of a stratum, of any codimension $k$: an inert morphism into $Y$ from a geometric $k$-atom times $\R^{n-k}$ (\lk{definition.20.2.3}{Definition\nobreakspace 20.2.3\null }); geometric atoms correspond to the atoms of $\Mol_n^+$ (\lk{theorem.20.2.5}{Theorem\nobreakspace 20.2.5\null }).

\begin{introresult}{Theorem E (Exit-Path Theorem)}
  For every $n\geq0$ and every escaping pasting diagram $Y$, there is an equivalence $\Win(Y)\simeq\Exit(\R^n,Y)^{\op}$, natural in zooms, between atomic windows and the opposite exit-path $\infty$-category of the stratification of $\R^n$ by the dimension of the strata of $Y$.
  For every $0\leq k\leq n$, the union $\Str_k(Y)$ of the strata of codimension $k$ satisfies $\Sing(\Str_k(Y))\simeq\Gen_k(\mol Y)$, and for compact $Y$,
  \[
    \Shv^{\mathrm{cbl}}(\R^n,Y)\;\simeq\;(\Cpd_n)_{/\Gen(\mol Y)}.
  \]
  \hfill(\lk{theorem.20.6.12}{Theorem\nobreakspace 20.6.12\null }, \lk{corollary.20.6.13}{Corollary\nobreakspace 20.6.13\null }, \lk{corollary.20.7.8}{Corollary\nobreakspace 20.7.8\null })
\end{introresult}

Generators are strata and computads are constructible sheaves: the stratified homotopy type of a pasting diagram is the generating computad of its molecule.

\subsection*{Rigidity and the Pasting Theorem}
\label{sec:intro-rigidity}

The pasting theorems of Johnson, Power, Street and Steiner assert that a diagram of a suitable combinatorial shape, labelled in a strict $n$-category, has a unique composite \cite{Joh89}, \cite{Pow91}, \cite{Str91}, \cite{Ste93}.
In $(\infty,n)$-categories the question changes.
A strict $n$-polygraph attaches sets of generators along globular boundaries in strict $n$-categories \cite{Bur93}, but the same attachments, performed by pushouts in $\Catn{n}$, can create homotopy: for one object with two scalar $n$-generators $a,b$, the space of $n$-cells that use each of them once is $S^{n-1}$, the configuration space of two labelled points in $\R^n$ up to homotopy (\lk{proposition.21.1.17}{Proposition\nobreakspace 21.1.17\null }).
The question becomes which computads $X$ generate a \emph{gaunt} free $(\infty,n)$-category, that is, one equivalent to a strict $n$-category whose only invertible cells are identities; such computads are called \emph{pasting} (\lk{definition.6.1.1}{Definition\nobreakspace 6.1.1\null }).
The homotopy $n$-polygraphs $\Pol_n^{\mathrm{htpy}}$ of Chanavat are the strict polygraphs whose attachments remain pushouts in every $\Catn{k}$ \cite{Cha26}, and the question of which polygraphs these are is open in general.
Campion states that polygraphs of torsion-free complexes are homotopy polygraphs (\cite[{Theorem~5.11}]{Cam23c}), and Chanavat proved this for directed complexes with frame-acyclic molecules (\cite[{first theorem of the introduction}]{Cha26}).
Hadzihasanovic proved that the molecules of regular directed complexes have no combinatorial symmetries \cite{Had24}; Theorem~F shows that the absence of symmetries, now taken in $\Mol_k$, is the exact condition.
A molecule $P\in\Mol_k$ is \emph{rigid} if $\Aut_{\Mol_k}(P)\simeq\ast$.
The only obstruction is symmetry: a presentation by sets of generators gives a strict $n$-category exactly when all of its shapes are rigid.

\begin{introresult}{Theorem F (Rigidity and the Pasting Theorem)}
  Let $n\geq0$ and let $X$ be an $n$-computad.
  \begin{enumerate}[label=\textup{(\roman*)}]
    \item \emph{Rigidity.} $\Free X$ is gaunt if and only if the generator spaces of $X$ are discrete and every $k$-molecule, $0\leq k\leq n$, that admits a labelling in $X$ is rigid.
    \item \emph{Strictness.} If $\Free X$ is gaunt, the sets $\pi_0\Gen_k(X)$ of generators form a homotopy $n$-polygraph $X^{\mathrm{str}}$ with $\Free X\simeq\Free_{\Pol_n}(X^{\mathrm{str}})$, and $X\mapsto X^{\mathrm{str}}$ is an equivalence from the category $\Cpd_n^{\mathrm{paste}}$ of pasting $n$-computads to the category $\Pol_n^{\mathrm{htpy}}$ of homotopy $n$-polygraphs.
  \end{enumerate}
  \hfill(\lk{corollary.6.3.8}{Corollary\nobreakspace 6.3.8\null }, \lk{theorem.6.3.5}{Theorem\nobreakspace 6.3.5\null }, \lk{theorem.6.1.12}{Theorem\nobreakspace 6.1.12\null })
\end{introresult}

As an application, we obtain a pasting theorem in every dimension $n\geq0$.
Let $\Lambda$ be an augmented directed complex with a finite loop-free unital basis in degrees at most $n$, in the sense of Steiner \cite[{Definitions~3.1, 3.4 and~3.5}]{Ste04}.
Then every molecule labelled in the computad of atoms of $\Lambda$ is rigid, and the strict $n$-category $\nu\Lambda$ is the free $(\infty,n)$-category on this computad (\lk{theorem.6.4.5}{Theorem\nobreakspace 6.4.5\null }).

The two directions of~(i) are two sides of one fact.
By Theorem~C, the $n$-cells of $\Free X$ are the homotopy orbits $X(P)_{h\Aut(P)}$ of labellings of molecules, and these form a set when the labellings form sets and the shapes are rigid; this gives the converse direction.
The forward direction carries the substance: a single labelling in a gaunt free $(\infty,n)$-category removes every symmetry of a shape, in every dimension, with no hypothesis of loop-freeness or positivity on the shape (\lk{theorem.6.3.5}{Theorem\nobreakspace 6.3.5\null }).
The criterion thus reduces a global question about a presentation to the automorphisms of individual shapes.
For instance, the composite $\mathsf b_n\circ\mathsf b_n$ of two walking scalar $n$-cells has the automorphism space $\Omega\R P^{n-1}$, so it admits no labelling in a pasting computad; in particular, for $n\geq2$, no computad with a scalar $n$-generator is pasting.
By~(ii), combinatorial pasting theory is the theory of pasting computads: the free strict $n$-category on a homotopy polygraph is its free $(\infty,n)$-category, and the labelled pasting diagrams that draw each of its $n$-cells form a contractible space (\lk{corollary.16.2.4}{Corollary\nobreakspace 16.2.4\null }).

\subsection*{One-step Segalification and its exact locus}
\label{sec:intro-segalification}

Colimits of $(\infty,n)$-categories are computed by Segalification $\Lseg$ followed by univalent completion $\Luniv$.
On $\Theta_n$, the first step takes a single formula, in every dimension (\lk{corollary.8.9.9}{Corollary\nobreakspace 8.9.9\null }).
Theorem~G says for which shapes this remains true, and the answer can be read off the picture.
In dimension~$1$, Barkan and Steinebrunner computed Segalification in one step by the necklaces of Dugger and Spivak \cite{DS11}, simplices joined end to end (\cite[{Theorem~A}]{BS25}).
On $\Mol_n^+$, the active--inert factorization replaces strings of beads by \emph{active necklaces}: for an active morphism $f\colon A\actto B$, factoring each composite of an atomic occurrence in $A$ with $f$ as an active map followed by an inert one, and gluing the resulting beads, gives a presheaf $N_f\to\yo B$ (\lk{definition.8.3.3}{Definition\nobreakspace 8.3.3\null }).
The one-step necklace functor $\NecOp$ evaluates a presheaf $F$ at $P$ as the colimit of the spaces $\Map(N,F)$ over active maps $P\actto B$ and necklaces $N\to\yo B$ (\lk{theorem.8.3.25}{Theorem\nobreakspace 8.3.25\null }).

\begin{introresult}{Theorem G (Exact locus of one-step Segalification)}
  Let $n\geq0$.
  \begin{enumerate}[label=\textup{(\roman*)}]
    \item For $P\in\Mol_n$, the comparison $(\NecOp F)(P)\to(\Lseg F)(P)$ is an equivalence for every presheaf of spaces $F$ on $\Mol_n^+$ if and only if it is one for every presheaf of sets, if and only if $\Gen_k(P)$ is discrete for every $k\geq1$, if and only if every stratum of codimension $1\leq k\leq n-2$ of the pasting diagrams of $P$ is contractible.
    \item The comparison is an equivalence for all $P$ if and only if $n\leq2$.
    \item For every $F$, the comparison is an equivalence on $\Theta_n$, and $\Lseg F\simeq\colim_{m\geq0}\NecOp^mF$.
  \end{enumerate}
  \hfill(\lk{theorem.8.9.8}{Theorem\nobreakspace 8.9.8\null }, \lk{corollary.20.7.2}{Corollary\nobreakspace 20.7.2\null }, \lk{theorem.8.8.25}{Theorem\nobreakspace 8.8.25\null }, \lk{theorem.8.3.15}{Theorem\nobreakspace 8.3.15\null })
\end{introresult}

The range $1\leq k\leq n-2$ is geometric: points and arcs, the strata of codimension $n$ and $n-1$, are contractible, and objects do not obstruct.
In \lk{figure.0.6}{Figure\nobreakspace I.6\null }, the globe $c_3$ and the walking scalar $\mathsf b_3$ pass, while the suspended scalar $\Sigma\mathsf b_2$, whose codimension-$1$ stratum is a punctured plane with $\Gen_1\simeq S^1$, fails: for a set-valued presheaf built from a square-zero commutative monoid, Segalification creates a circle that no active necklace under $\Sigma\mathsf b_2$ can wrap around $\Gen_1(\Sigma\mathsf b_2)$ (\lk{proposition.8.9.6}{Proposition\nobreakspace 8.9.6\null }).
Since globular sums satisfy~(i), $\NecOp$ computes colimits in $\Seg(\Theta_n)\simeq\fCatn{n}$ in one step in every dimension (\lk{corollary.8.9.9}{Corollary\nobreakspace 8.9.9\null }).

\begin{figure}[bp]
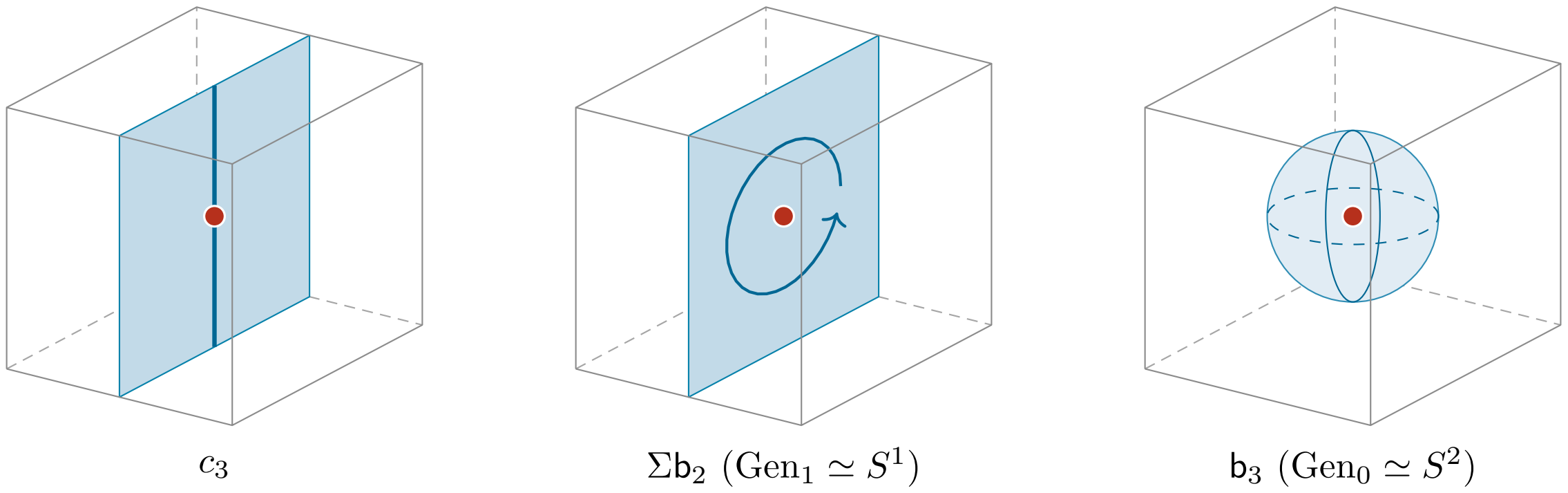

  \centering
  \dg{8}{423.7771pt}{134.36148pt}{0.0pt}
  \caption{Three $3$-atoms in $\FlagR{3}$ with a single $3$-generator: the $3$-globe $c_3$, the suspended scalar $\Sigma\mathsf b_2$ (punctured plane), and the walking scalar $\mathsf b_3$ (punctured space). The circle and sphere indicate deformation retracts of the complementary strata.}
  \label{fig:intro-spheres}
\end{figure}

\subsection*{The Localization Formula for Univalent Completion}
\label{sec:intro-completion}

Segalification supplies composites but does not identify equivalent cells.
In dimension~$1$, Rezk's completion realizes the simplicial diagram of maps from walking equivalences (\cite[{\S14}]{Rez00}).
In higher dimensions, equivalent parallel $k$-cells must be joined by paths in every degree $0\leq k<n$, and the shapes of $\Theta_n$ no longer suffice.
Ayala and Francis propose a formula for the completion of $F$ at $T\in\Theta_n$ \cite[{Proposition~2.4}]{AF18}: the colimit, over $U\in\Theta_n$, of the spaces of maps $T\times G(U)\to F$, where $G(U)$ is the groupoidification of $U$.
Under the usual conventions, in which $G(U)$ is a set-valued nerve and products are formed in presheaves, this formula does not compute univalent completion for $n\geq2$.
For example, let $F$ be the nerve of the strict $2$-category with two objects $a,b$, two parallel arrows $f,g\colon a\to b$, and an invertible $2$-cell between them.
Its only invertible arrows are identities, so every map $c_1\times G(U)\to F$ is constant in the direction of $G(U)$; on $c_1$, the formula yields four components $\id_a,\id_b,f,g$, whereas the completion has three, because the invertible $2$-cell joins $f$ to $g$.

Molecules supply the missing shapes.
A cell of $\Luniv F$ of shape $X$ need not come from $F(X)$, because its boundary may have to move along invertible cells of $F$; a larger molecule $A$ records these moves.
A \emph{localization presentation} of $X\in\Mol_n$ is a morphism $r\colon A\actto X$ with a set $S$ of path components of positive-dimensional generators of $A$ such that $r$ exhibits $X$ as the localization $A[S^{-1}]$ (\lk{definition.10.3.1}{Definition\nobreakspace 10.3.1\null }).
Write $F(A)_{S\textup{-inv}}\subseteq F(A)$ for the elements that send every generator in $S$ to an invertible cell (\lk{definition.10.2.9}{Definition\nobreakspace 10.2.9\null }).

\begin{introresult}{Theorem H (Localization Formula for Univalent Completion)}
  For every $n\geq0$, every $X\in\Mol_n$ and every $F\in\Seg(\Mol_n^+)$, there is an equivalence, natural in $F$,
  \[
    \colim_{(r\colon A\actto X,\,S)\in\Res_{\mathrm{loc}}(X)^{\op}}F(A)_{S\textup{-inv}}
    \;\xrightarrow{\;\simeq\;}\;
    (\Luniv F)(X),
  \]
  whose component at $(\id_X,\varnothing)$ is the completion unit; countably many presentations suffice.
  \hfill(\lk{theorem.10.7.3}{Theorem\nobreakspace 10.7.3\null }, \lk{corollary.10.7.5}{Corollary\nobreakspace 10.7.5\null }, \lk{corollary.22.3.11}{Corollary\nobreakspace 22.3.11\null })
\end{introresult}

In the example above, the formula gives the right answer.
The $2$-globe with its $2$-cell inverted is a localization presentation of the arrow, $c_2[S^{-1}]\simeq c_1$, and at this presentation the invertible $2$-cell of $F$ joins $f$ to $g$, so that three components remain.

For $n=1$ and $X=c_0$, localization presentations are finite chains of inverted arrows, and Theorem~H is Rezk's description of the objects of the completion (\lk{example.10.7.4}{Example\nobreakspace 10.7.4\null }).
From dimension~$2$ on, a generator may become invertible without lying in $S$ (\lk{example.10.3.3}{Example\nobreakspace 10.3.3\null }).
Part~I proves the formula algebraically when $X$ has a localization presentation with discrete generator spaces, for instance for every $X\in\Theta_n$.
Part~III removes this hypothesis geometrically: erasing strata of a pasting diagram inverts them (\lk{theorem.22.1.10}{Theorem\nobreakspace 22.1.10\null }), and every compact diagram is connected by a path to a coarsening of a convex polyhedral partition, whose strata are contractible (\lk{theorem.22.2.2}{Theorem\nobreakspace 22.2.2\null }, \lk{theorem.22.3.10}{Theorem\nobreakspace 22.3.10\null }).

\subsection*{The geometric Gray tensor product}
\label{sec:intro-gray}

Cartesian products of free $(\infty,n)$-categories are not free: for $a,b\geq1$, $c_a\times c_b$ is not a molecule (\lk{proposition.4.3.1}{Proposition\nobreakspace 4.3.1\null }).
The monoidal structure that governs lax transformations is the lax Gray tensor product \cite{Gra74}, \cite{Ste04}, \cite{AL20}, \cite{Cam23b}.
In pictures it is the product, tilted.
Its geometry is visible on two arrows, each drawn as a point on $\R$.
Placing them along $x_1$ and $x_2$, their cartesian product is a pair of coordinate axes in $\R^2$, which violates the flag condition because one axis is horizontal.
Shearing by the inverse of a positive lower unitriangular matrix tilts the horizontal axis so that both are graphs over $x_2$; scanning upwards across the crossing reverses the order of the two arrows and produces the directed interchange $2$-cell of the lax Gray square (\lk{figure.0.7}{Figure\nobreakspace I.7\null }).

\begin{figure}[bp]
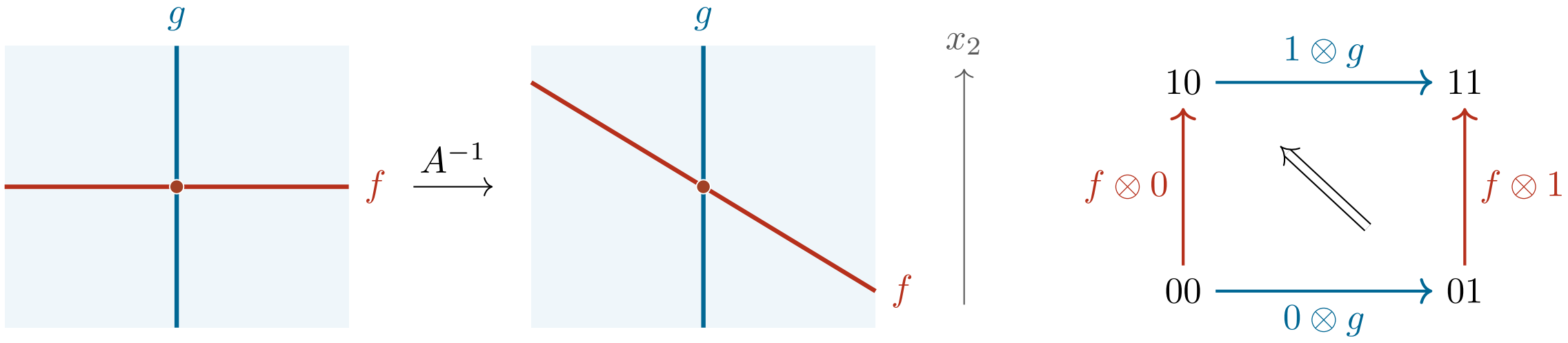

  \centering
  \dg{9}{429.83209pt}{96.95413pt}{0.0pt}
  \caption{Shearing the cartesian product of two $1$-globes by the inverse $A^{-1}$ of a positive lower matrix $A$ restores the flag condition and produces the lax Gray square $c_1\otimes c_1$ in Steiner orientation.}
  \label{fig:intro-gray}
\end{figure}

In dimension $m$, the same repair calls for positivity of minors.
Call $A\in\mathrm{GL}_m(\R)$ \emph{flag-positive} if all its initial-column minors $\det A[I;1,\ldots,q]$ are positive.
Diagrams on the line are \emph{alternating}, a sign-variation condition that products preserve (\lk{definition.24.2.4}{Definition\nobreakspace 24.2.4\null }, \lk{proposition.24.2.27}{Proposition\nobreakspace 24.2.27\null }), and every compact diagram can be tilted into alternating position.
Up to the signs of its columns, $A$ is flag-positive exactly when every trailing projection $\last_{m-q}\circ A^{-1}$ is injective on alternating sets (\lk{proposition.24.2.17}{Proposition\nobreakspace 24.2.17\null }), and then $A^{-1}$ carries alternating escaping families to escaping pasting families by an equivalence whose homotopy class does not depend on $A$ (\lk{theorem.24.2.16}{Theorem\nobreakspace 24.2.16\null }, \lk{theorem.24.2.41}{Theorem\nobreakspace 24.2.41\null }).
The Pascal matrices $\bigl(\binom{i-1}{j-1}\bigr)_{i,j}$ are flag-positive and commute with stabilization $-\times\R$ (\lk{theorem.24.3.8}{Theorem\nobreakspace 24.3.8\null }).
Transporting the product along these comparisons defines the geometric Gray tensor product $\otimes^{\mathrm{geo}}$ on $\PastR[+]{\omega}=\colim_n\PastR[+]{n}$ (\lk{construction.24.5.7}{Construction\nobreakspace 24.5.7\null }).
For compact diagrams $X$ and $Y$, a representative of $X\otimes^{\mathrm{geo}}Y$ is $A^{-1}(A_2Y\times A_1X)$ for flag-positive frames $A_1,A_2,A$ adapted to $X$ and $Y$, whose strata are sheared products of strata (\lk{proposition.25.7.10}{Proposition\nobreakspace 25.7.10\null }).

\begin{introresult}{Theorem I (Gray-Monoidal Nerve Theorem)}
  The colimit over $n$ of the Escape Moduli equivalences is a monoidal equivalence,
  \[
    \mol\colon\bigl(\PastR[+]{\omega},\,\otimes^{\mathrm{geo}},\,\GlobeR{0}{0}\bigr)\xrightarrow{\;\simeq\;}\bigl(\Mol_\omega^+,\,\otimes,\,c_0\bigr),
  \]
  and the space of monoidal structures on $\Mol_\omega^+$ that extend the Gray tensor product of cubes and descend along Segalification is contractible.
  This structure induces Campion's Gray tensor products on $\fCatn{\omega}$, on $\Catn{\omega}$ and on every $\Catn{n}$.
  \hfill(\lk{theorem.25.7.2}{Theorem\nobreakspace 25.7.2\null }, \lk{theorem.25.5.7}{Theorem\nobreakspace 25.5.7\null })
\end{introresult}

Uniqueness rests on two algebraic facts: the Gray cubes are \emph{total}, so that their occurrences are all their top-dimensional cells (\lk{theorem.25.4.6}{Theorem\nobreakspace 25.4.6\null }), and inert morphisms lift through products (\lk{theorem.8.5.5}{Theorem\nobreakspace 8.5.5\null }).
Existence is geometric, and Day--Segal descent follows from exit-path Seifert--van Kampen applied to oblique cuts (\lk{theorem.25.6.4}{Theorem\nobreakspace 25.6.4\null }).

\section*{How the proofs work}
\label{sec:intro-proofs}

Eight ideas carry the monograph.
\begin{enumerate}[label=\textup{(\arabic*)}]
  \item \emph{Shapes are supports.} The active--inert factorization factors every cell of a free $(\infty,n)$-category uniquely through a molecule, because computads are free categories with inert functors, $\Cpd_n\simeq(\Free_n)^{\Inert}$ (\lk{proposition.1.2.15}{Proposition\nobreakspace 1.2.15\null }, \lk{theorem.2.6.2}{Theorem\nobreakspace 2.6.2\null }).
  \item \emph{All composites at once.} $\Mol_n$ is the nerve of one simplicial free category, the universal chains, and Cofree Recognition reduces every comparison with it to a test on generators (\lk{corollary.9.2.15}{Corollary\nobreakspace 9.2.15\null }, \lk{theorem.9.3.9}{Theorem\nobreakspace 9.3.9\null }).
  \item \emph{Geometry is free.} Transverse cuts make the families of compact diagrams the top cells of free $(\infty,n)$-categories, generated by the families whose initial frame is an atom (\lk{theorem.14.5.11}{Theorem\nobreakspace 14.5.11\null }, \lk{theorem.14.9.14}{Theorem\nobreakspace 14.9.14\null }).
  \item \emph{Generators are cones.} An atomic family is determined by its boundary and its tail (\lk{theorem.15.3.18}{Theorem\nobreakspace 15.3.18\null }).
  \item \emph{Piecewise linearity makes germs exact.} For PL families, the frontier condition forces conical structure (\lk{theorem.13.4.38}{Theorem\nobreakspace 13.4.38\null }), and local products integrate (\lk{theorem.12.1.12}{Theorem\nobreakspace 12.1.12\null }).
  \item \emph{Subdiagrams are zooms.} Nested collared boxes realize nested occurrences, and core chains connect escaping families to them (\lk{theorem.17.3.20}{Theorem\nobreakspace 17.3.20\null }, \lk{theorem.19.6.1}{Theorem\nobreakspace 19.6.1\null }).
  \item \emph{Cuts are composites, and generators occur once.} Strong transverse cuts are binary composites, and every generator has a contractible space of occurrences evaluating to its cell; these give the nerve and exit-path theorems (\lk{lemma.19.8.9}{Lemma\nobreakspace 19.8.9\null }, \lk{theorem.7.2.35}{Theorem\nobreakspace 7.2.35\null }).
  \item \emph{Positivity is directedness.} Positive minors turn products of stratifications into lax Gray products (\lk{theorem.24.2.16}{Theorem\nobreakspace 24.2.16\null }).
\end{enumerate}

\subsection*{The Compact Moduli Theorem: free generation, cones and recognition}
\label{subsec:intro-proof}

A functor $\Mol_n\to\PastR{n}$ built by drawing composites would have to compare every expression of a molecule as a pasting tree, coherently in families and compatibly with every substitution.
The proof runs in the other direction.
For each directed degree $k$, the space $\PastR{n}_k$ of compact families over $\DSt{k}$ is the space of top cells of a free $(\infty,n)$-category $\ArrayR{n}_k$, and the simplicial free category $\ArrayR{n}_\bullet$ is recognized as the resolution $\UChain{n}{\bullet}=(\Free U_n)^{\bullet+1}(\{\bullet\})$ of Theorem~B\textup{(b)}.
The proof has three steps.

\emph{Step 1: transverse cuts and free generation.}
In the plane, a horizontal cut may cross strings provided it misses vertices, whereas a vertical cut must miss strings as well; two vertices at the same height may admit no separating vertical line, but a thin horizontal strip around them does (\lk{figure.0.8}{Figure\nobreakspace I.8\null }).
In $\FlagR{n}$, a cut $x_i=c$ of a box must miss the closures of the interior strata of codimension at least $i$ (\lk{definition.14.7.5}{Definition\nobreakspace 14.7.5\null }).
Cutting from $x_n$ down to $x_1$ isolates each vertex in a box in which it lies in the closure of every interior stratum, which characterizes the geometric atoms (\lk{theorem.14.7.19}{Theorem\nobreakspace 14.7.19\null }).
Clipping the cuts of one decomposition to the boxes of another gives a common refinement, so the choice of cuts contributes no homotopy.
Grids of moving pieces form reduced $n$-fold Segal spaces, the arrays $\ArrayR{n}_k$ (\lk{definition.14.5.5}{Definition\nobreakspace 14.5.5\null }), whose top cells are the families in $\PastR{n}_k$ and in which $-\times\R$ inserts identities (\lk{theorem.14.5.11}{Theorem\nobreakspace 14.5.11\null }).
By the Free Generation Theorem, $\ArrayR{n}_k$ is freely generated over $\ArrayR{n-1}_k$ by the families whose initial frame is a geometric atom, and every simplicial operator that preserves the initial vertex induces an inert functor (\lk{theorem.14.9.14}{Theorem\nobreakspace 14.9.14\null }); its proof freezes moving cuts on a fine barycentric subdivision (\lk{lemma.14.9.6}{Lemma\nobreakspace 14.9.6\null }).

\begin{figure}[bp]
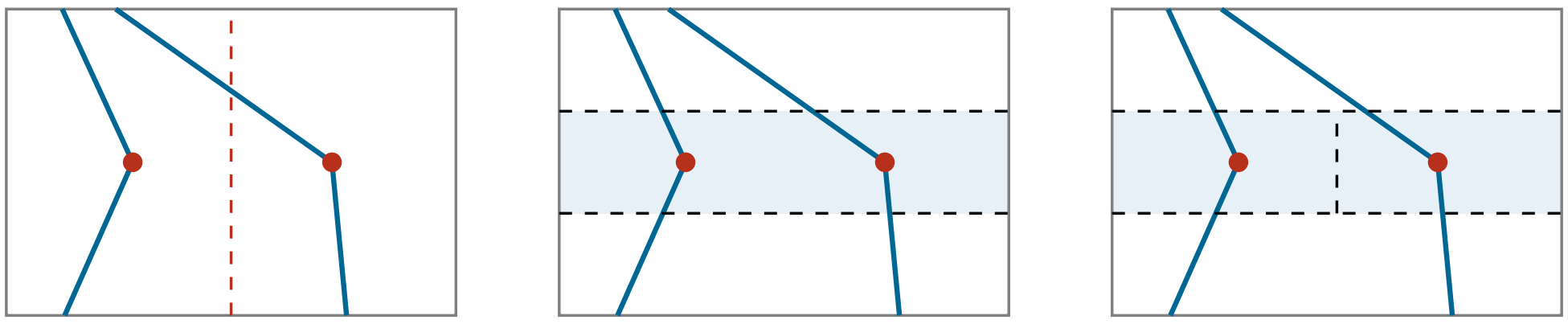

  \centering
  \dg{10}{364.84529pt}{72.9006pt}{0.0pt}
  \caption{On the left, every vertical line between the two vertices meets the right-hand string.
    Two horizontal cuts isolate a strip in which a vertical cut separates the vertices.}
  \label{fig:intro-slicing}
\end{figure}

\emph{Step 2: the Cone Classification.}
The face $d_0$ forgets the initial frame on which atomicity was tested.
For $n\geq1$ and $k\geq0$, an atomic family is determined, up to contractible choice, by its boundary family and its $d_0$-tail (\lk{theorem.15.3.18}{Theorem\nobreakspace 15.3.18\null }):
\[
  (\partial,d_0)\colon\Gen_n\bigl(\ArrayR{n}_k\bigr)\xrightarrow{\;\simeq\;}\partial\PastR{n}_k\mathop{\times}_{\partial\PastR{n}_{k-1}}\PastR{n}_{k-1}.
\]
Radial coning straightens every atomic family onto a radial reference that agrees with it on the prescribed boundary and tail (\lk{theorem.15.2.33}{Theorem\nobreakspace 15.2.33\null }).
Instead of choosing straightenings continuously in families, the proof shrinks a straightening into a small block by PL homogenization and pulls the radial reference back along it.
Two straightenings differ by an automorphism of the radial reference, which preserves every radial stratum once shrunk, so the two pullbacks are equal, not merely isomorphic (\lk{lemma.15.3.7}{Lemma\nobreakspace 15.3.7\null }).
Letting the block shrink to a point deformation-retracts the atomic families onto radial references.

\emph{Step 3: Cofree Recognition.}
A simplicial free $(\infty,n)$-category $Z_\bullet$ whose initial-vertex-preserving operators are inert maps to $\UChain{n}{\bullet}$, and this map is an equivalence if and only if every face $d_0$ passes the cell test
\[
  \Gen_j(Z_k)\xrightarrow{\;\simeq\;}\Map(\partial c_j,Z_k)\mathop{\times}_{\Map(\partial c_j,Z_{k-1})}\Map(c_j,Z_{k-1})
  \qquad(k\geq0,\ 0\leq j\leq n)
\]
(\lk{theorem.9.3.9}{Theorem\nobreakspace 9.3.9\null }); all higher simplicial coherences are forced at once.
For $Z_\bullet=\ArrayR{n}_\bullet$, the test in dimension $j\geq1$ is the Cone Classification in dimension $j$.
Hence $\ArrayR{n}_\bullet\simeq\UChain{n}{\bullet}$, and evaluating at $c_n$ gives the Compact Moduli Theorem through Theorem~B\textup{(b)}.

\subsection*{The Escape Moduli Theorem: nested boxes and core chains}

Algebraically, active maps and nested occurrences form a double $\infty$-category $\Nest_n$, and $\Mol_n^+$ is its staircase $\Stair(\Nest_n)$, a complete Segal space with an active--inert factorization system (\lk{theorem.7.1.41}{Theorem\nobreakspace 7.1.41\null }).
Geometrically, chains of strictly nested collared boxes $B_0\boxin\cdots\boxin B_b$ inside compact families form a double space $\NestR{n}$ (\lk{figure.0.5}{Figure\nobreakspace I.5\null }\textup{(b)}).
Collapsing an inner box to a single generator, while remembering its boundary, recovers the substitution span of an occurrence; relativizing free generation to clusters of boxes (\lk{theorem.17.2.41}{Theorem\nobreakspace 17.2.41\null }) proves the Nested Box Theorem $\NestR{n}\simeq\Nest_n$ (\lk{theorem.17.3.20}{Theorem\nobreakspace 17.3.20\null }).
It remains to compare escaping families with box staircases.
A \emph{core chain} enhances an escaping $k$-simplex by nested boxes $B_0\boxin\cdots\boxin B_k$ such that the fibre over the $m$th vertex extends its restriction to $B_m$ outwards without new strata (\lk{definition.19.2.1}{Definition\nobreakspace 19.2.1\null }).
Forgetting the boxes and forgetting the exterior both give equivalences (\lk{theorem.19.4.6}{Theorem\nobreakspace 19.4.6\null }, \lk{theorem.19.3.8}{Theorem\nobreakspace 19.3.8\null }): exhausting collars sends successive exteriors to infinity, and gluing cores builds sections (\lk{lemma.19.3.6}{Lemma\nobreakspace 19.3.6\null }).
Together they give $\PastR[+]{n}\simeq\Stair(\NestR{n})$ (\lk{theorem.19.6.1}{Theorem\nobreakspace 19.6.1\null }), and hence the Escape Moduli Theorem.

\subsection*{Why piecewise linear}
\label{subsec:intro-pl}

The definition of a pasting diagram imposes neither conical charts nor constructibility across the directed parameter.
For partitions into smooth submanifolds, the frontier condition does not imply conical structure: the graph of $z=r^{-1}\sin(r^{-1})$ over $r=\sqrt{x^2+y^2}>0$, the $z$-axis and the two regions they separate satisfy the frontier condition, yet admit no conical chart at the origin.
For PL families, the frontier condition, closed skeleta and conical structure are equivalent (\lk{theorem.13.4.38}{Theorem\nobreakspace 13.4.38\null }), and across directed rows the frontier condition cannot be dropped (\lk{counterexample.13.4.43}{Counterexample\nobreakspace 13.4.43\null }).
Piecewise linearity makes the germ of a transition exact: in a triangulation with a given point as a vertex, the segments to that point stay in open simplices, so a finite fan of tangent rays reproduces the partition near the point (\lk{figure.0.9}{Figure\nobreakspace I.9\null }).
Lexicographic induction on codimension and directed degree integrates these fans by the PL Ehresmann Theorem (\lk{theorem.12.1.12}{Theorem\nobreakspace 12.1.12\null }).
The price is that scalar rescaling $(x,r,h)\mapsto hx/r$ is not jointly PL; moving boxes and shrinking straightenings use PL homogenization in barycentric coordinates instead (\lk{theorem.13.4.32}{Theorem\nobreakspace 13.4.32\null }).

\begin{figure}[tbp]
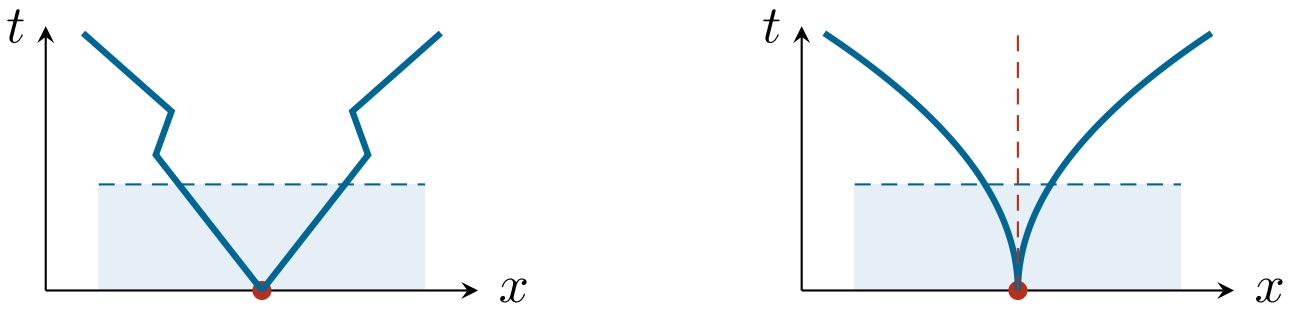

  \centering
  \dg{11}{247.96404pt}{62.26263pt}{0.0pt}
  \caption{Left: in a PL split, each outgoing branch begins with a linear segment of distinct slope, so the tangent rays reproduce the partition in the shaded strip. Right: the smooth curves $x=\pm0.45t^2$ share a single tangent at $t=0$, losing a branch.}
  \label{fig:intro-germ}
\end{figure}

\section*{Other geometric frameworks}
\label{sec:intro-comparison}

Two programmes are closest to ours, and both inspired this monograph.

\subsection*{Constructible bundles}
\label{subsec:intro-constructible-bundles}

Ayala, Francis and Rozenblyum proposed a category $\mathcal B\mathsf{un}$ of constructible bundles over products of stratified and extended simplices (\cite[{Construction of $\mathcal B\mathsf{un}$}]{AFR18b}), and defined a cellular realization that sends the $k$-globe to a vari-framed disk of dimension $k$ \cite{AFR18a}.
As recorded in their erratum, automorphisms of vari-framed disks are not contractible in higher dimensions, which restricts the stated full faithfulness of cellular realization in \cite{AFR18a} to $n<3$ (\cite[{Automorphisms of disks}]{AFR18a}, \cite[{Full faithfulness}]{AFR18a}, \cite[{Erratum}]{AFR18a}).
We adopt from \cite{AFR18b} the separation of directed transitions from deformations in families over $\DSt{k}\times\Delta^p$ (\cite[{Description by families}]{AFR18b}), but work in the dual codimension convention inside the fixed space $\FlagR{n}$.
Vari-framed disks do not appear.

\subsection*{Manifold diagrams, trusses and meshes}
\label{subsec:intro-manifold-diagrams}

Dorn and Douglas \cite{DD21}, \cite{DD22} and Heidemann \cite{Hei23}, \cite{Hei24} study stratifications of $\R^n$ through their projections to a coordinate flag, continuing Dorn's associative $n$-categories \cite{Dor18} and the zigzag construction of Reutter and Vicary \cite{RV19}, \cite{HRV22}.
This monograph takes two things from these works: projections to a coordinate flag, with Heidemann's convention of projecting to the last coordinates (\cite[{Definition~3.1.0.1}]{Hei24}); and the principle, which Dorn and Douglas recall as long known, that isotopies of diagrams express coherences (\cite[{Outlook}]{DD22}).
It disagrees with them about one deformation, Trimble's \emph{sliding crossing} (\cite[{Example~4.2.3.1}]{Hei24}), and much follows from it.
Its approach differs from theirs in its starting point, its local condition, its morphisms and the homotopy types it obtains.
The proof of Theorem~A uses no result of these works.
Their conjectures concern the approximation of framed stratifications by manifold diagrams (\cite[{Approximation conjecture}]{DD22}), smooth structures, and the comparison of associative $n$-categories with weak $n$-categories (\cite[{Comparison conjecture}]{Dor18}); Theorem~A does not rely on them.

\emph{Starting point.}
Molecules are defined algebraically, in the three equivalent ways of Theorem~B, and geometry enters only through Theorem~A.
The works above start from framed stratifications or from combinatorial data, and Heidemann proposes constructing free $(\infty,n)$-categories on diagrammatic computads from labelled manifold diagrams (\cite[{Construction~4.4.3.1}]{Hei24}).

\emph{Local condition.}
A manifold diagram is a tame stratification that is framed conical at every point (\cite[{Manifold diagrams}]{DD22}), or that is covered by stable framed basics (\cite[{Definition~4.2.2.2}]{Hei24}).
Condition~(2) of a pasting diagram asks for local products over $\last_d$ only on the open skeleton $Y^{\geq d}$.
The difference shows from dimension~$3$ on, in the sliding crossing (\lk{figure.0.10}{Figure\nobreakspace I.10\null }).
Two strands in $\R^3$, whose projections cross, end at a vertex.
Push the crossing upwards until it reaches the vertex and disappears.
In our theory this is a path in $\PastR{3}_0$, realized by a PL shear, although it admits no framed product chart at the vertex and its trace in $\R^4$ is not framed conical (\lk{proposition.13.7.9}{Proposition\nobreakspace 13.7.9\null }, \lk{remark.13.7.7}{Remark\nobreakspace 13.7.7\null }).

Heidemann excludes this move on purpose, following Trimble.
The order in which strands enter a vertex matters, and if a deformation could permute them, every monoid would have to be commutative (\cite[{\S4.2.3}]{Hei24}).
We keep the move, and nothing becomes commutative, because the vertex remembers the crossing that it absorbs.
Hold the boundary of the picture fixed.
When a crossing $\sigma$ slides into a vertex $\alpha$, the generator at the vertex stays the same, but its source is now attached through $\sigma$: the vertex reads $\alpha\circ\sigma$, and not $\alpha$.
The picture changes, but the cell that it draws does not.
This is the content of the homotopy orbits in Theorem~C, where deformations act on diagrams and labels together.
In $\Mol_3$, the first and the last picture are the same molecule, so a space of pictures that computes molecules has to contain a path between them.

\begin{figure}[tbp]
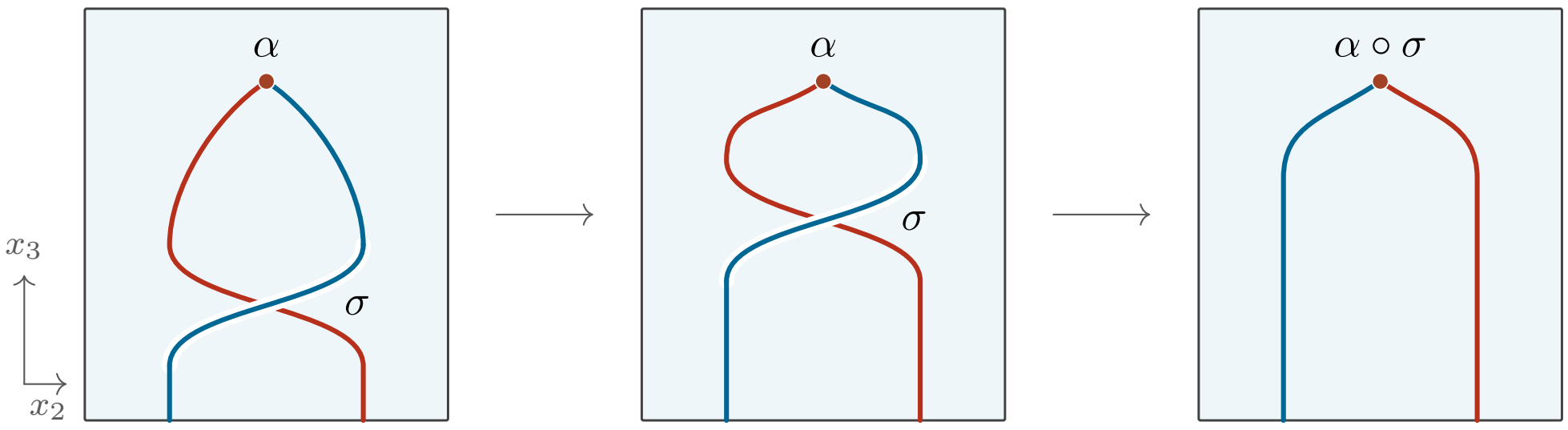

  \centering
  \dg{12}{369.75015pt}{100.53297pt}{0.0pt}
  \caption{The sliding crossing in $\FlagR{3}$, projected to the last two coordinates.
    The crossing $\sigma$ rises until the vertex absorbs it, and the vertex records it.
    All three pictures draw the same $3$-cell.}
  \label{fig:intro-sliding}
\end{figure}

\emph{Morphisms.}
In Heidemann's theory, deformations of manifold diagrams are framed isotopies, which are invertible (\cite[{Manifold diagram bundles}]{Hei24}); directed structure is intended to enter through the meshes that cut a diagram (\cite[{Theorem~4.2.5.1}]{Hei24}), and diagrammatic computads are defined to invert active bordisms of meshes (\cite[{Definition~4.4.1.1}]{Hei24}).
In $\PastR[+]{n}$, a morphism is a directed family of diagrams in which strata split, vanish or escape to infinity; the active morphisms perform composition and identity insertion and are not invertible, and with the inert morphisms, represented by zooms, they form an orthogonal factorization system (\lk{definition.18.4.5}{Definition\nobreakspace 18.4.5\null }, \lk{theorem.19.7.2}{Theorem\nobreakspace 19.7.2\null }).
Heidemann's meshes also have directed bordisms, for which an active--inert factorization is stated in \cite[{active--inert factorization of bordisms}]{Hei24}; the difference is that here the diagrams themselves, with their isotopies, split, vanish and escape.

\emph{Homotopy types.}
Dorn and Douglas study the classification of manifold diagrams up to framed stratified homeomorphism by combinatorial normal forms (\cite[{Combinatorialization of manifold diagrams}]{DD22}), and the trusses and meshes that serve as shapes are intended to form ordinary categories of finite objects (\cite[{Equivalence of meshes and trusses}]{DD21}, \cite[{Observation~3.3.2.6}]{Hei24}, \cite[{Corollary~4.3.1.7}]{Hei24}).
In $\Mol_n$, the composite of two walking scalar $n$-cells has the automorphism space $\Omega\R P^{n-1}$: the infinite cyclic group for $n=2$, and a space with $\pi_{n-2}\cong\Z$ for $n\geq3$ (\lk{proposition.21.1.21}{Proposition\nobreakspace 21.1.21\null }).
Since $\Mol_n$ and $\Mol_n^+$ have the same equivalences, no category whose objects have finite automorphism groups is equivalent to either of them for $n\geq2$, and no $(1,1)$-category is for $n\geq3$ (\lk{corollary.21.1.22}{Corollary\nobreakspace 21.1.22\null }).
Trusses and meshes are rigid by design, and Heidemann passes to manifold diagrams to recover homotopy types: in the plane, his spaces are stated to contain the configuration spaces $\Conf_m(\R^2)/\fS_m$ as components (\cite[{Example~4.2.3.7}]{Hei24}), which are components of $\PastR{2}_0$ as well (\lk{proposition.21.1.19}{Proposition\nobreakspace 21.1.19\null }).
The two theories part ways in dimension~$3$, at the sliding crossing.

We do not know whether they agree once the sliding crossing is allowed.

\section*{Structure of the monograph}
\label{sec:intro-reading}

The twenty-five chapters form four parts, followed by \lk{appendix.A}{Appendix\nobreakspace A\null }, which restates external results in our notation and supplies proofs where the manuscript needs a form not stated in the source.
\begin{itemize}
  \item \textbf{Part~I, Computads, Atoms, and Molecules} (\lk{chapter.1}{Chapter\nobreakspace 1\null }--\lk{chapter.10}{Chapter\nobreakspace 10\null }): active and inert functors, computads, molecules and atoms, operations on molecules (suspension, dualities, Gray closure), the algebraic nerve theorem and the Flagged--Segal Equivalence, pasting computads and rigidity, occurrences, active necklaces, Cofree Recognition, and the algebraic Localization Formula.
  \item \textbf{Part~II, PL Stratified Spaces} (\lk{chapter.11}{Chapter\nobreakspace 11\null }, \lk{chapter.12}{Chapter\nobreakspace 12\null }): conically-PL spaces, coarsening cylinders, and the PL Ehresmann Theorem.
  \item \textbf{Part~III, The Moduli Theorems} (\lk{chapter.13}{Chapter\nobreakspace 13\null }--\lk{chapter.23}{Chapter\nobreakspace 23\null }): pasting diagrams, automatic conical structure and PL homogenization; arrays, cones and the Compact Moduli Theorem; nested boxes and the Escape Moduli Theorem; the Geometric Nerve and Exit-Path Theorems; configurations; coarsenings and the Localization Formula at every molecule; automorphisms.
  \item \textbf{Part~IV, Gray Tensor Products} (\lk{chapter.24}{Chapter\nobreakspace 24\null }, \lk{chapter.25}{Chapter\nobreakspace 25\null }): flag-positive geometric Gray products, cube totality, and the Gray-Monoidal Nerve Theorem.
\end{itemize}

\begin{figure}[htbp]
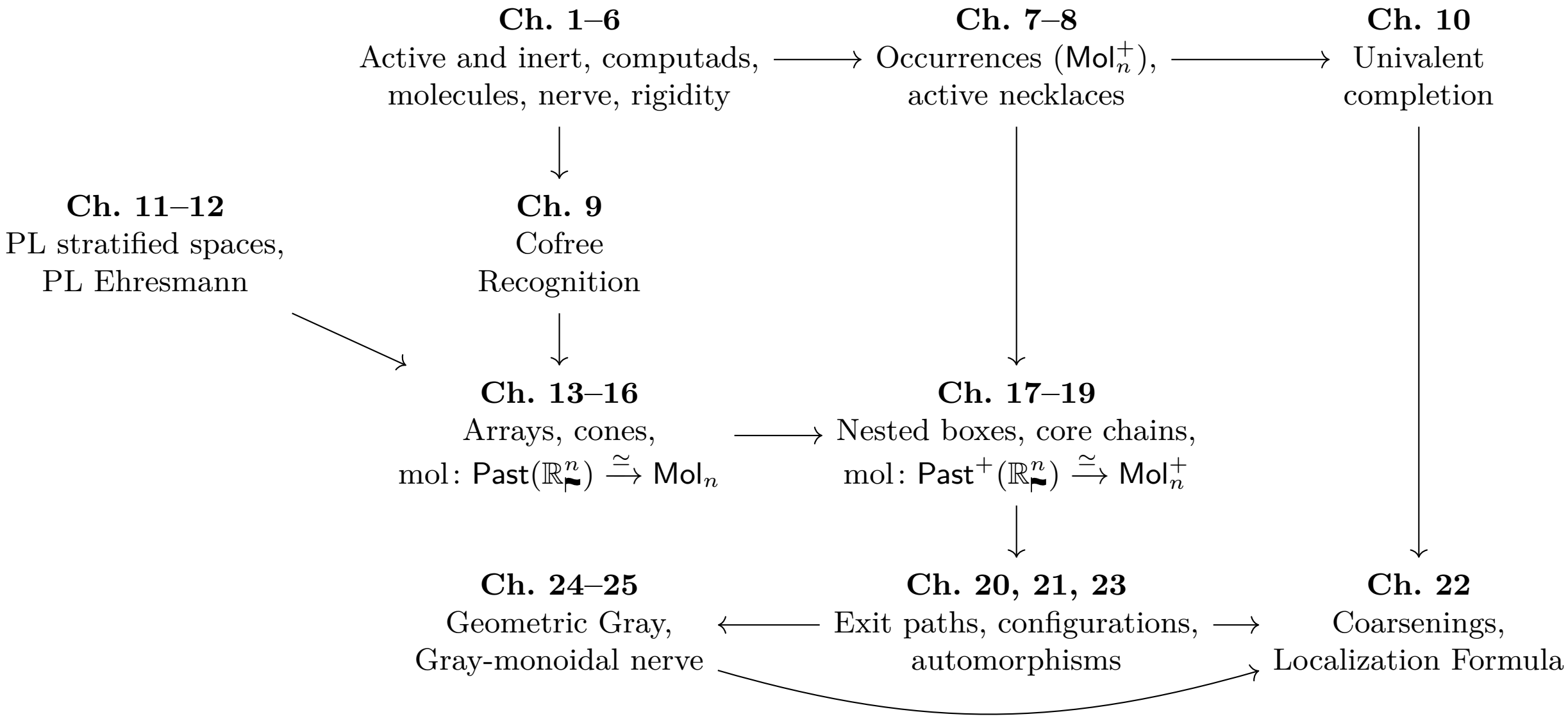

\centering
{\footnotesize
\[
  \dg{13}{465.50641pt}{102.4246pt}{113.5992pt}
\]
}
\caption{Logical dependencies between groups of chapters, computed from the recorded premises of every statement and proof.
Each arrow is a direct use of results, and every use of results between groups follows a directed path of arrows.
Not drawn: thirteen algebraic units placed in Chapters~23 and~25 depend only on Part~I and the appendix, and are used in Part~I.}
\label{fig:intro-architecture}
\end{figure}

\lk{figure.0.11}{Figure\nobreakspace I.11\null } shows the dependencies between groups of chapters, computed from the recorded premises of every statement and proof.
Parts~I and~II are independent of each other, and \lk{chapter.11}{Chapter\nobreakspace 11\null }, \lk{chapter.12}{Chapter\nobreakspace 12\null }, \lk{chapter.13}{Chapter\nobreakspace 13\null } and \lk{chapter.18}{Chapter\nobreakspace 18\null } use no result of Part~I.
Part~I is self-contained except for thirteen algebraic units placed in \lk{chapter.23}{Chapter\nobreakspace 23\null } and \lk{chapter.25}{Chapter\nobreakspace 25\null }, which use only Part~I and \lk{appendix.A}{Appendix\nobreakspace A\null }; among them is the Gray reflection lemma behind Campion's Gray tensor product, which the Gray closure of \lk{chapter.4}{Chapter\nobreakspace 4\null } and the necklace calculus of \lk{chapter.8}{Chapter\nobreakspace 8\null } use.
\subsection*{Reading paths}
\label{subsec:intro-reading}

Readers may take the following paths.
\begin{enumerate}[label=\textup{(\arabic*)}]
  \item \emph{One evening:} this introduction, \lk{section.3.1}{Section\nobreakspace 3.1\null }, and the figures of Part~III.
  \item \emph{Compact track, to Theorem~A for $\PastR{n}$:} \lk{chapter.1}{Chapter\nobreakspace 1\null }, \lk{chapter.2}{Chapter\nobreakspace 2\null }, \lk{section.3.1}{Section\nobreakspace 3.1\null } with \lk{lemma.3.2.1}{Lemma\nobreakspace 3.2.1\null } and \lk{lemma.3.2.2}{Lemma\nobreakspace 3.2.2\null }, \lk{chapter.9}{Chapter\nobreakspace 9\null }, Part~II, and \lk{chapter.13}{Chapter\nobreakspace 13\null }--\lk{chapter.15}{Chapter\nobreakspace 15\null }.
    This track takes the reduced complete $n$-fold Segal model (\lk{theorem.A.3.6}{Theorem\nobreakspace A.3.6\null }) from \lk{appendix.A}{Appendix\nobreakspace A\null }, whose proof uses four units of \lk{chapter.5}{Chapter\nobreakspace 5\null }.
  \item \emph{Escape track, to Theorem~A for $\PastR[+]{n}$:} add \lk{chapter.3}{Chapter\nobreakspace 3\null } up to \lk{section.3.4}{Section\nobreakspace 3.4\null }, \lk{section.7.1}{Section\nobreakspace 7.1\null }, and \lk{chapter.17}{Chapter\nobreakspace 17\null }--\lk{chapter.19}{Chapter\nobreakspace 19\null }.
  \item \emph{Algebraic track:} Part~I.
    Rigidity and the Pasting Theorem (Theorem~F) need only \lk{chapter.1}{Chapter\nobreakspace 1\null }--\lk{chapter.3}{Chapter\nobreakspace 3\null } and \lk{chapter.6}{Chapter\nobreakspace 6\null }; the exact locus (Theorem~G) needs \lk{chapter.1}{Chapter\nobreakspace 1\null }--\lk{chapter.8}{Chapter\nobreakspace 8\null }; the algebraic Localization Formula needs \lk{chapter.1}{Chapter\nobreakspace 1\null }--\lk{chapter.7}{Chapter\nobreakspace 7\null } and \lk{chapter.10}{Chapter\nobreakspace 10\null }.
  \item \emph{Geometric track, to Theorems~D and~E:} the escape track, Part~I, and \lk{chapter.20}{Chapter\nobreakspace 20\null }.
\end{enumerate}
Global notation and standing conventions follow this introduction.

\begin{table}[tbp]
\centering
\small
\SetArrayStretch{1.15}
\begin{tabular}{@{}l>{\raggedright\arraybackslash}p{0.34\textwidth}>{\raggedright\arraybackslash}p{0.46\textwidth}@{}}
\hline
\rule{0pt}{2.4ex}& \textbf{Result} & \textbf{Units}\\[.2em]
\hline
\rule{0pt}{3.2ex}A & Compact and Escape Moduli Theorems & \lk{theorem.15.4.2}{Theorem\nobreakspace 15.4.2\null }, \lk{theorem.19.7.2}{Theorem\nobreakspace 19.7.2\null }\\[.2em]
B & Three definitions of molecules & \lk{definition.3.1.1}{Definition\nobreakspace 3.1.1\null }, \lk{corollary.9.2.15}{Corollary\nobreakspace 9.2.15\null }, \lk{theorem.3.3.7}{Theorem\nobreakspace 3.3.7\null }\\[.2em]
C & Cells, configurations, free $\mathbb E_n$-algebras & \lk{proposition.16.2.1}{Proposition\nobreakspace 16.2.1\null }, \lk{proposition.21.1.11}{Proposition\nobreakspace 21.1.11\null }, \lk{theorem.21.1.12}{Theorem\nobreakspace 21.1.12\null }\\[.2em]
D & Geometric Nerve Theorem & \lk{theorem.20.1.18}{Theorem\nobreakspace 20.1.18\null }, \lk{theorem.5.3.28}{Theorem\nobreakspace 5.3.28\null }, \lk{corollary.20.1.21}{Corollary\nobreakspace 20.1.21\null }\\[.2em]
E & Exit-Path Theorem & \lk{theorem.20.6.12}{Theorem\nobreakspace 20.6.12\null }, \lk{corollary.20.7.8}{Corollary\nobreakspace 20.7.8\null }\\[.2em]
F & Rigidity and the Pasting Theorem & \lk{corollary.6.3.8}{Corollary\nobreakspace 6.3.8\null }, \lk{theorem.6.3.5}{Theorem\nobreakspace 6.3.5\null }, \lk{theorem.6.1.12}{Theorem\nobreakspace 6.1.12\null }\\[.2em]
G & Exact locus of one-step Segalification & \lk{theorem.8.9.8}{Theorem\nobreakspace 8.9.8\null }, \lk{theorem.8.8.25}{Theorem\nobreakspace 8.8.25\null }\\[.2em]
H & Localization Formula & \lk{theorem.10.7.3}{Theorem\nobreakspace 10.7.3\null }, \lk{corollary.22.3.11}{Corollary\nobreakspace 22.3.11\null }\\[.2em]
I & Gray-Monoidal Nerve Theorem & \lk{theorem.25.7.2}{Theorem\nobreakspace 25.7.2\null }, \lk{theorem.25.5.7}{Theorem\nobreakspace 25.5.7\null }\\
\hline
\end{tabular}
\caption{The main theorems of the Introduction and the units that prove them.}
\label{tab:intro-concordance}
\end{table}

\section*{Future Work and Collaboration}
\label{sec:future-work}

I am currently using my agents to work on adapting this framework to the theory of $(\infty,n)$-categories with adjoints.
In this context, the Compact Moduli Theorem (\lk{theorem.15.4.2}{Theorem\nobreakspace 15.4.2\null }) becomes a Tangle Hypothesis with singularities.
We have tentative definitions of $\Mol_n^{\mathsf{adj}}$, which ought to be equivalent to an $(\infty,1)$-category of substratifications of $\mathbb{R}^n$ without any flag-compatibility condition.
Atoms become basics, computads become tangential structures, and free categories with adjoints are conjecturally equivalent to categories of geometric tangles.
A significant bottleneck is to find a univalent definition of tangles.
Collaboration is encouraged: please reach out to me at \href{mailto:pbustillo@u.northwestern.edu}{\nolinkurl{pbustillo@u.northwestern.edu}} if you'd like to help build this next part of the theory, or help formalize this manuscript.
The project has a public repository: \repositorylink.

\endgroup
\begingroup 
\nn{}

\section*{AI methodology}
\label{sec:intro-ai-methodology}

Every line of this book was written solely by AI, this section and ``Future Work and Collaboration'' being the only exceptions: they were manually edited by me, the author, and intentionally represent my views.
In these few words, I'd like to share, in as much detail as I can, how this manuscript came to be.
In particular, I hope this section clarifies my personal contribution.
To cut a long story short, I defined molecules, pastings, and many other core definitions.
I formulated as conjectures most of the main theorems, sometimes gave proof sketches and ideas, but wrote none of the technical steps.
I also acted as a research project director, deciding what directions to explore as the theory was developed, making judgement calls on taste and elegance.

Between 11 September and 25 December 2026, I sent 1{,}081 prompts, totaling 109{,}314 words, to seven models from three companies - the equivalent of a book of 300 to 400 pages.
The agents processed about 24.8 billion tokens, launched 3{,}446 subagents and made 925 commits.
They wrote this book of 1{,}022 pages, in 70{,}378 lines of \LaTeX{}, and 234{,}797 lines of current research notes, 174{,}300 in \LaTeX{} and 60{,}497 in Markdown, not counting archives and superseded versions.
No human, including me, has checked the proofs line by line: validity is only guaranteed by the many rounds of AI-assisted proof-checking, the largest of which was a line-by-line audit by GPT-6.3 Astra on 16--17 December. It ran in Codex for 17.4 hours, with 1{,}649 subagents and 2.1 billion tokens, and used 190\% of the weekly allowance of a premium seat on OpenAI's business plan (\$125 a month).

\subsection*{My motivation}

I learned category theory in early 2020, as the COVID-19 pandemic started, and was quickly interested in making sense of the obscure definitions of bicategories and tricategories.
I then started working on higher category theory, and learned about the many models of $(\infty,n)$-categories.
They are known to present equivalent theories \cite[{Unicity Theorem}]{BSP21}, and each makes some constructions easy and others laborious.
Segalification has a formula for $n$-fold simplicial spaces, albeit an iterated one, but other definitions don't.
Univalent completion has no easy formula for $n \geq 2$.
The Gray tensor product is still relatively inconvenient to define except for cubical models.
But the true flaw of these definitions goes beyond their inability to provide a useful calculus: they simply feel somewhat arbitrary.
Like many others, I was interested in a \textbf{canonical} collection of shapes to define higher categories.

The mathematical principle inspiring this book precedes any of its definitions: an algebraic structure is presented by a few operations (generators) and axioms (relations), but what it \emph{is} is everything they generate, organized into a single structure.
The Introduction explains this idea in more detail, in its comparison with Lawvere theories.
I wanted the same for higher categories: the space of all ways to compose cells at every level, computed rather than imposed by coherence axioms.
In this book it is a space of \textit{pasting diagrams} of $\mathbb{R}^n$ (\lk{theorem.15.4.2}{Theorem\nobreakspace 15.4.2\null }).
In dimension one it consists of configurations of points on a line (\lk{example.16.1.8}{Example\nobreakspace 16.1.8\null }), and for $n\geq2$ its component containing a composite of $k$ copies of the walking scalar $n$-cell is the unordered configuration space $\mathrm{Conf}_k(\mathbb{R}^n)/\Sigma_k$ (\lk{proposition.21.1.19}{Proposition\nobreakspace 21.1.19\null }).

Around 2023 I tried to define $\PastR{n}$ as a ``moduli space of all pasting shapes'', inspired by the $\Bun$ of Ayala, Francis and Rozenblyum \cite{AFR18b}, without finding a convincing formulation.
I knew $\PastR{n}$ ought to be equivalent to some canonical algebraic structure, but I didn't yet have the idea for $\Mol_n$, which could validate or invalidate a candidate geometry.
In July 2026 I found a first definition of $\Mol_n$, through the inductive characterization of \lk{theorem.3.3.7}{Theorem\nobreakspace 3.3.7\null }, and on 5 August 2026 I formulated a first precise smooth version of \lk{theorem.15.4.2}{Theorem\nobreakspace 15.4.2\null } as the \textit{Moduli Conjecture}.

\subsection*{From the conjecture to the book}

In 2026, the work went through four stages: the conjecture was tested and corrected in September and October; its central step, the Segal condition, was proved at the end of October; the first complete proof was assembled on 10--13 November; and from 17 November the proof was rewritten into this book.
\lk{table.0.5}{Table\nobreakspace 5\null } lists the main events, and \lk{figure.0.12}{Figure\nobreakspace 12\null } shows the growth of the manuscript and of the notes.
Until 13 November three models from OpenAI did all of the work; from 15 November models from three companies worked side by side (\lk{table.0.6}{Table\nobreakspace 6\null }).

\begin{table}[ht]
\centering\footnotesize
\begin{tabular}{@{}p{0.17\linewidth}p{0.65\linewidth}r@{}}
\hline
Date & Event & Pages\\
\hline
Early 2020 & The question: the shapes of composition in higher categories. & \\
2023 & First attempt at a moduli space of pasting shapes. & \\
Mar 2026 & Pasting shapes for one-step Segalification, a dead end; the idea of \SemanTeX{} explored. & \\
Jul 2026 & First definition of $\Mol_n$. & \\
5 Aug 2026 & First statement of the Moduli Conjecture. & \\
11 Sep--23 Oct 2026 & Testing: Astra's runs find no proof; Pro's counterexample (12 Oct); piecewise-linear topology replaces smoothness (22--23 Oct). & \\
25 Oct--1 Nov 2026 & The Segal condition: a 477-page dossier proves the binary case; my strategy; Pro's 31-page proof. & 83\\
5 Nov 2026 & Pro's obstruction; the flag condition. & \\
10--13 Nov 2026 & The first proof: Astra builds it, Pro supplies the key step, Sol completes it. & 226\\
17--18 Nov 2026 & Opus's outline; migration to this repository; Carbon's rewrite. & 208\\
20 Nov 2026 & Neon proves the Escape Moduli Theorem. & \\
23 Nov--1 Dec 2026 & Blueprint and ballot; Neon's second edition; compression; Gray tensor product and univalent completion. & 489\\
3--7 Dec 2026 & Book-wide style pass. & 712\\
8--11 Dec 2026 & Cross-vendor audit; a gap found and repaired. & 933\\
13--19 Dec 2026 & Consolidation; line-by-line audit; repairs. & 1{,}020\\
\hline
\end{tabular}
\caption{Chronology of the project, 2020 -- 19 December 2026. Pages: a measured page count of the working draft during or just after the period; from 4 December 2026 the page layout is that of this book. Pro is ChatGPT-6 Pro; Astra and Sol are GPT-6 Astra and GPT-6.1 Sol; Carbon and Neon are Gemini~4 Carbon and Gemini~4 Neon; Fable and Opus are Claude Fable 5.2 and Claude Opus 5.5 (\lk{table.0.6}{Table\nobreakspace 6\null }).}
\label{tab:aimeth-timeline}
\end{table}

\begin{figure}[ht]
\centering
\includegraphics[width=\linewidth]{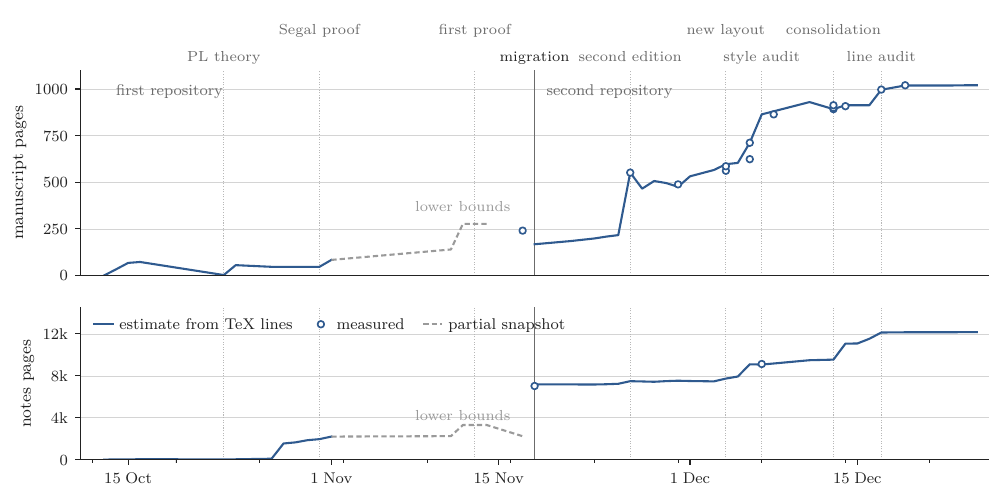}
\caption{Growth of the manuscript (top) and of the research notes (bottom), 13 October -- 25 December 2026. Circles are measured page counts; lines are estimates from \LaTeX{} line counts. Before 18 November (solid rule), the manuscript curve adds up the parallel drafts of the first repository; the circle on 17 November is the 241-page draft that preceded Carbon's. The jump of the notes at the migration is imported history, not new writing. The page layout changed on 4 December.}
\label{fig:aimeth-scale}
\end{figure}

\emph{Testing the conjecture, 11 September -- 23 October.}
In September I shared a \$200 monthly OpenAI subscription with friends, who generously let me run very long jobs on it.
I discussed the conjecture with ChatGPT-6 Pro (``Pro'') in the ChatGPT web interface, and gave it to GPT-6 Astra (``Astra'') in the goal mode of OpenAI's Codex, in which an agent pursues a stated goal for hours and delegates parts of it to subagents; \emph{goal time} below is the time measured by its goal timer.
From 14 September to 12 October, nine such goals ran for 30.5 hours of goal time and used 1.24 billion tokens without producing a proof; the longest, on 2--3 October, ran for 18.7 hours of total goal time.
On 12 October, when asked for a proof, Pro returned a counterexample in dimension~20 within two hours using rational homotopy theory.
Examining it exposed difficulties in the smooth setting I had chosen, and on 22--23 October I abandoned smoothness for piecewise-linear topology.
I defined conically-PL stratified spaces and spent much effort on a definition of PL constructible bundles to organize them as an $(\infty,1)$-category $\Bun^{\mathsf{PL}}$ - these definitions are my main geometric contribution.
At the time, building such a PL theory was more important to me than proving the Moduli Conjecture, and I was using the latter merely as a test of these notions.
Ironically, the final theorems of this manuscript need neither as a hypothesis: conicality, for instance, became a theorem (\lk{theorem.13.4.41}{Theorem\nobreakspace 13.4.41\null }).
These first weeks set a strong pattern for the project: \emph{the models were better adversaries than provers}.
They are exceptionally useful to design definitions meant to satisfy some conjecture, as they can find very niche counterexamples in minutes, allowing for fast iteration.
I wouldn't say they can autonomously fix the definitions with taste unless very clear requirements can be written for them, like a spec sheet (it's otherwise very difficult to prevent goalpost shifting and definition hacking).
From then on almost every change to the definitions answered a counterexample, and the dependency graph of the project now records more than 170 of them.

\emph{The Segal condition, 25 October -- 1 November.}
As a first step towards the conjecture, and as a test of my definitions, I first focused on proving the Segal condition for a compact moduli space $\cBun^{\mathsf{PL}}$.
From 25 to 29 October Pro, Astra and GPT-6.1 Sol (``Sol'') worked on it without a strategy from me: three Codex runs took 13.6 hours of goal time, about 780 million tokens and 29 subagents, and Pro worked in threads spanning more than a day.
They produced a dossier of 477 pages that proved only the binary case, and on 29 October their status file still recorded the step as open.
After reading their proof strategy, I found it very unnatural and I suggested a new approach, refined with Astra over an hour, and on 30 October sent it to Pro as a 162-word prompt.
Within five and a half hours Pro returned a proof of 31 pages with no conditional hypotheses, fifteen times shorter than the dossier; it entered the draft on 1 November.

\emph{The first proof of the Conjecture, 5 -- 13 November.}
On 5 November Pro found an obstruction to the conjecture, which I answered by fixing the flag condition to an open neighbourhood of the strata, following our usual dance of counterexamples and fixes.
The conjecture then had two halves: that the moduli space is a complete Segal space, and that it is then equivalent to the $\infty$-category of molecules.
From 10 to 13 November the three OpenAI models worked on both together.
Pro had no access to the repository, so I carried files between it and the others.
A single Astra session built the proof in the repository: over 52 hours it ran for 27 hours of goal time with 243 subagents, used 1.5 billion tokens and grew the draft from 91 to 226 pages.
Overnight on 11--12 November Pro wrote a proof that the first half implies the second.
On the morning of 12 November Astra's audit found errors in it, and Pro repaired them within an hour and a half; at 13:18 Astra claimed a complete proof, but by 17:33 it had found gaps, recorded them as three hypotheses, and downgraded its claim to a proof conditional on them.
On 13 November Pro found errors in these hypotheses and revised its argument, while I started a run of Sol at maximal effort.
Sol found gaps in Pro's revision, completed the argument and claimed a complete proof at 15:09; after I questioned the claim, it confirmed it at 16:52.
This was the first proof, with no conditional hypotheses, of what is now \lk{theorem.15.4.2}{Theorem\nobreakspace 15.4.2\null }.
The Sol run took 11.2 hours of goal time, 1.3 billion tokens and 53 subagents; in all, from 14 September to 13 November, Codex's goal mode ran for 111 hours of goal time, with 7 billion tokens and 551 subagents.

\emph{From a proof to a book, 17 November -- 19 December.}
The first proof was a patchwork in a repository that had grown out of control: agents could no longer find what was already proved, and proved it again or contradicted it.
On 17 November I asked Claude Opus 5.5 (``Opus'') to rewrite Astra's tentative outline into a more elegant one; it returned a 16-page outline after sixteen minutes, and Astra closed its gaps in an hour and a half, correcting some of Opus's claims.
The same afternoon, with a new design of \SemanTeX{} as explained below, Astra began moving everything this book needs into a fresh repository built on it.
On 18 November Gemini~4 Carbon (``Carbon'') replaced the chaotic, patchwork 241-page draft, in five hours, by a cohesive 13-chapter manuscript of 208 pages following the new outline.
The proof printed in this book descends from that rewriting, not from the proof of 13 November.
Two days later Gemini~4 Neon (``Neon'') proved the Escape Moduli Theorem (\lk{theorem.19.7.2}{Theorem\nobreakspace 19.7.2\null }).

Pro remained the adversary: on 17 November, without access to the repository, it found a purely algebraic counterexample to one-step Segalification in every dimension $n\geq3$; Neon verified it the next day, and it turned a formula into a theorem identifying where the formula holds (\lk{theorem.8.9.8}{Theorem\nobreakspace 8.9.8\null }).
The following four weeks shaped the book: a blueprint by Claude Fable 5.2 (``Fable''), Opus and Neon, which I settled on a ballot of 122 cards (an \texttt{HTML} questionnaire written by the AI and responded to by me); a second edition of 552 pages, written by Neon in an afternoon on 26 November; a compression to 451 pages; a research burst from 29 November that added the Gray tensor product and univalent completion; a book-wide style pass that inserted and resolved 2{,}214 annotations; the cross-vendor audit of 8--11 December, described below, which found a gap that Pro repaired; a consolidation; and, from 15 to 19 December, a line-by-line audit and a last round of repairs.
In December Neon and I also found the cube totality behind the uniqueness of the Gray tensor product (\lk{theorem.25.4.6}{Theorem\nobreakspace 25.4.6\null }).
The book reached 933 pages on 11 December, shrank to 892 in the consolidation, and has 1{,}022 pages today, after the repairs.
Measured by the last edit of each line, 44\% of the present manuscript was written by remote Antigravity sessions (almost all Neon), 34\% by Opus, which merged the repairs of December, 15\% by Astra in the cloud, and 7\% by local Codex and Antigravity sessions.

\subsection*{\SemanTeX}

\SemanTeX{} is the tool that made this volume of mathematics navigable, and I consider it the most important methodological choice of the project.
I started designing it back in March 2026.
The goal is to add semantics to \LaTeX{} through hidden commands (meaning, they don't appear in the rendered \texttt{PDF}) which make it easy to navigate by CLI, the dependency graph of all nodes (definitions, results or proofs), but also allow for hybrid semantic and lexicographic search of units.
In this project it began on 14 October and was rebuilt on 16--18 November.
It now has about 7{,}700 lines of Python and 28 commands.
\begin{itemize}
    \item \textbf{Units.} Every definition, result and proof is a unit with a \LaTeX{} label and a one-sentence description of its content.

    \item \textbf{References.} Units cite each other with \texttt{\textbackslash use} for a logical dependency or with \texttt{\textbackslash mention} otherwise; hidden variants of both are omitted from the PDF. 
    A statement with several proofs selects one.

    \item \textbf{The graph.} The tool reads these references as a directed acyclic graph and answers the questions an agent needs answered: what this proof uses, what depends on this lemma, where an idea already appears.
\end{itemize}
The graph has about 81{,}000 nodes and 47{,}000 direct logical dependencies.
The 203 papers of the literature whose sources are kept contribute 11{,}241 statements and 5{,}943 proofs; our own units include 16{,}844 statements and 10{,}315 proofs.
The manuscript has 2{,}262 statements, 1{,}325 proofs and 17{,}222 explicit premises (\lk{figure.0.13}{Figure\nobreakspace 13\null }).

\begin{figure}[ht]
\centering
\includegraphics[width=\linewidth]{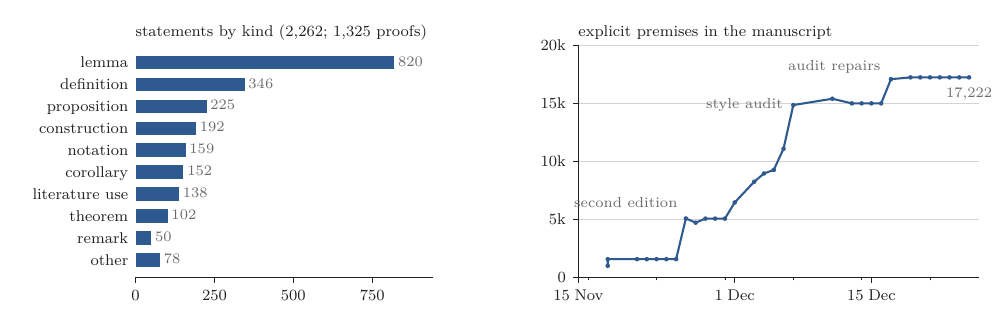}
\caption{The manuscript in the \SemanTeX{} graph: its statements by kind on 25 December (left), and the number of explicit logical premises it records, from the move to the present repository to 25 December (right).}
\label{fig:aimeth-graph}
\end{figure}

Its effect on the agents was large and measurable.
Agents called \SemanTeX{} 720 times in the five weeks before the migration and 22{,}458 times in the four weeks after it, mostly to read units by label, while Codex agents' searches through raw \LaTeX{} files fell from 4{,}396 in the week before the migration to a handful a week.
The manuscript went from 3.4 recorded premises per proof on 18 November to 13.0 today, partly because the style rules of 3--7 December demanded it.
I could ask what a theorem really depends on and get an answer read off the recorded premises, and a referee could be handed an exact list of units and premises instead of a chapter.

\subsection*{The cast and the cost}

Until 13 November 2026 I relied on the shared OpenAI subscription.
On that date Northwestern University gave me a premium seat on its OpenAI business plan, and a friend and colleague shared half of a premium seat on a Claude Team plan with me. On 17 November 2026 I was admitted to Google's program giving up to 10{,}000 scientists six months of Antigravity's highest tier.
At monthly list prices this access is worth \$387.50 a month (\$125 for the OpenAI seat, \$62.50 for half of the Claude seat, \$200 for the equivalent Google plan), and I used it almost always to its limits.
At per-token API prices, the Codex and Claude Code work alone would have cost about \$12{,}900; the Antigravity and ChatGPT usage is not included, for lack of prices or records.
Of the 24.8 billion tokens, about 170 million were output, some 1{,}600 output tokens for every word of my prompts; the rest was mostly context read again from the cache.
Everything ran from one laptop with 8~GB of memory, which nearly crashed on 9 December with all three vendors running.

\begin{table}[ht]
\centering\footnotesize
\begin{tabular}{@{}llrrrrr@{}}
\hline
Interface & Models & Prompts & Words & Sessions & Tokens (billions) & Subagents\\
\hline
ChatGPT (web) & ChatGPT-6 Pro & 178 & 25{,}431 & 60 & -- & --\\
Codex & GPT-6 Astra, Sol & 584 & 50{,}227 & 98 & 14.56 & 2{,}512\\
Antigravity & Gemini~4 Carbon, Neon & 161 & 17{,}364 & 43 & 2.45 & 222\\
Claude Code & Claude Fable 5.2, Opus 5.5, 5.6 & 158 & 16{,}292 & 28 & 7.80 & 712\\
\hline
Total & seven models & 1{,}081 & 109{,}314 & 229 & 24.81 & 3{,}446\\
\hline
\end{tabular}
\caption{The interfaces and models, with my prompts and the agents' recorded tokens and subagents, 11 September -- 25 December 2026. Astra ran as versions 6 to 6.3 and Sol as versions 6.1 and 6.2. Four prompts to two other models are omitted. Codex and Antigravity ran both locally and in the cloud. ChatGPT records no token counts. Pro had no access to the repository and received files as attachments; the other interfaces worked directly in it.}
\label{tab:aimeth-cast}
\end{table}

The roles in \lk{table.0.6}{Table\nobreakspace 6\null } followed availability and price as much as ability; they are not rankings.
\begin{itemize}
\item \textbf{Pro} was the most inventive: it found most of the counterexamples that changed the definitions, proved key steps and was the harshest referee. Its safety filter blocked six of my requests on 4--7 December, five to simplify chapters of this book and one to audit two of them.
\item \textbf{Astra} ran the long autonomous sessions that built, checked and integrated. \textbf{Sol} ran the decisive session of 13 November and later became the default subagent, because it is cheaper.
\item \textbf{Carbon} wrote the 208-page draft in a day. \textbf{Neon} wrote the largest share of the present text, proved theorems and found real gaps, but was also the quickest to declare work verified.
\item \textbf{Fable}, used in only six sessions because of its price, brought the most ideas per session of the two Claude models. \textbf{Opus} designed outlines and blueprints, wrote the style rules with me, adjudicated disputes and coordinated the audit, at a cost of about \$3{,}600 at API prices.
\end{itemize}
All of the models shared many habits that cost me much time: inventing vague descriptive terminology that I could not decode without their private reasoning or large amounts of raw notes, constantly renaming established objects with single letters,\dots
I designed with Opus a series of stylistic instructions to help control such behavior.

No other person took part in the research or the writing.
Until late October 2026 I worked on the project part-time, alongside other research projects: I only sent 325 prompts on 32 of the 51 days from 11 September to 31 October.
From November I worked on this project full-time, except Thanksgiving week and the weekends around it, when I prompted only lightly: 756 prompts on 46 of the 55 days to 25 December.
My busiest day was 17 November, with 63 prompts between 7:40 and 21:44.
My median prompt was 55 words long and the longest 1{,}303; about an eighth of the words were pasted rather than typed (\lk{figure.0.14}{Figure\nobreakspace 14\null }).
In September about half of my messages asked for proofs, counterexamples or checks; in December about a quarter did, although their number did not fall.
The rest organized the work or took decisions: I answered 392 cards on nine ballots.

\begin{figure}[ht]
\centering
\includegraphics[width=\linewidth]{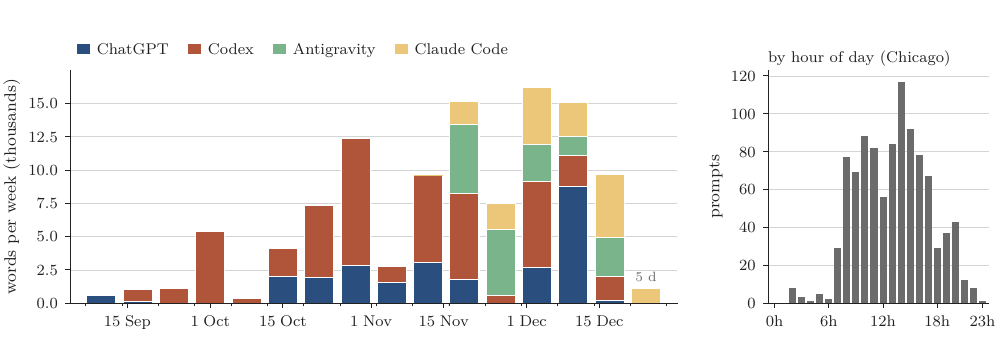}
\caption{Words of my prompts per week, by interface (pasted text included), and my prompts by hour of the day. ChatGPT is the web interface (mostly Pro); Codex runs Astra and Sol; Antigravity runs Carbon and Neon; Claude Code runs Fable and Opus.}
\label{fig:aimeth-prompts}
\end{figure}

\subsection*{How far it is checked}

I know the definitions, statements and main proof strategies of this book, some of which I designed, but I do not know the technical details inside most lemmas.
Pro audited every chapter on 7 December 2026, and in the audit of 8--11 December, described below, every chapter was read by Opus reviewers, mostly checking text written by models of other companies.
The Compact Moduli Theorem \lk{theorem.15.4.2}{Theorem\nobreakspace 15.4.2\null } rests, through recorded premises, on 687 statements of the manuscript, 61 of them are results quoted from the literature; the Escape Moduli Theorem \lk{theorem.19.7.2}{Theorem\nobreakspace 19.7.2\null } rests on 969, 69 of them quoted.
Formalization in the Lean proof assistant was attempted twice and set aside for now as the cost was prohibitive.

The audit of 8--11 December shows both the strength and the limits of this checking.
On 23 November Fable had demoted the one-step Segalification theorem in its blueprint; I asked Neon, which named the one proposition the theorem still relied on; I judged that reliance acceptable and kept the theorem.
The step then survived 48 commits to its chapter and five passes declared clean or verified, the last on 7 December, until Opus's audit found the gap again on 8 December.
Seventeen Opus reviewers read the manuscript's 57{,}700 lines in chunks, 5 more read across chapters and 5 rechecked every finding. Pro received the whole manuscript in a single file and 10 self-contained prompts written by Opus; Neon, Astra and Sol wrote and cross-checked repairs.
Pro proposed the repair on 10 December; it passed two independent reviews and entered the manuscript on 11 December.
The audit found no false endpoint statement among the 7 main theorems, 10 gaps, all true statements with a missing step, and about 40 slips. Of 64 repair items, 44 had passed a second check by 9 December.
The one substantial gap lay outside the premises of the two Moduli Theorems.

The largest check came next. On 16 and 17 December Astra 6.3 audited the book line by line in Codex's goal mode, following a plan prepared with Opus, until it ran out of allowance: it had used the 90\% left that week and a full reset, hence 190\%.
It ran for 17.4 hours of goal time, with 1{,}649 subagents, seven at a time, and about 2.1 billion tokens.
Everything the two Moduli Theorems rest on was read three times independently, the introduction and the rest of the book twice, and a judge ruled on every reported problem.
Both Moduli Theorems stand: no problem was confirmed in their statements or in their printed proofs.
But 129 statements of the book were false or meaningless as printed, mostly because of a missing hypothesis, a degenerate case or a wrong index, and 216 proofs had a wrong or missing step; 122 of the affected results are used by the Moduli Theorems.
Of the 302 repairs, 301 were accepted by another agent, including those of all these 122 results.
The run has two limits: the allowance ended before the third reading of the rest of the book could start, and a single model read, judged, repaired and refereed.
So after Opus had put the repairs and 1{,}944 minor corrections into the text, Neon refereed 305 statements and proofs, including every repair that changes a statement behind the Moduli Theorems, and read the proofs of both theorems from end to end: both proofs passed, but 37 of the 305 needed repair again, 15 of them for a real mathematical defect.
All were repaired by 19 December.

I intend to read most of the book closely over the coming months, but I see no reason to hold back its release until then: it should be public, so that anyone can read and check it.
The project has a public repository: \repositorylink.
I am personally convinced that AI models are significantly better than mathematicians at finding errors - this project for example exposed many errors in published peer reviewed mathematical papers.
I thus have a great level of confidence in the validity of these results.

\subsection*{What I learned}

\begin{itemize}
\item \textbf{Use models as adversaries first.} A counterexample is usually cheaper to check than a proof, though not always right: the first one in this project was an artifact. Keep every counterexample.
\item \textbf{Never let the finder verify.} On 1 October I added as a rule that the model instance that finds an idea should never be the one that verifies it. The record supports a stronger rule: the checks that caught real errors paired different models, most often from different companies, while five earlier passes had declared the Segalification step sound.
\item \textbf{When possible, tell the models how to prove.} A strategy of 162 words did in five hours what five days of autonomous runs and 780 million tokens had not done.
\item \textbf{Navigation is the real problem.} Past a few hundred thousand lines, notes are useful to agents only if they form a graph that the agents can query.
\item \textbf{AI needs the opposite writing advice from humans.} Mathematicians are told to write more prose. AI agents write stories that evoke a proof, so my style rules push them towards symbols: never describe in words a step that can be written with symbols.
\item \textbf{Shorter is not simpler, but length must be measured.} Every wave of simplification by every model grew the text, by up to a hundred pages: a request to simplify without a length target is in effect a request for more explanation.
\end{itemize}

\subsection*{Acknowledgments}

I thank Google, Northwestern University and a friend and colleague who prefers to remain anonymous for access to these tools, and Naruki Masuda for helpful conversations and for his interest in the idea.

\endgroup 
\endgroup 
\begingroup 
\nn{}

\chapter*{Notation and conventions}\addcontentsline{toc}{chapter}{Notation and conventions}\label{chap:notation}
\markboth{\MakeUppercase{Notation and conventions}}{\MakeUppercase{Notation and conventions}}

This chapter collects the global notation and standing conventions of the monograph so that each chapter may be read independently.
Notation local to a single chapter is introduced where it is used.
The principal correspondences between algebraic objects and their geometric counterparts are collected in \lk{table.0.3}{Table\nobreakspace I.3\null }.

\section*{Principal categories, spaces, and operators}

\subsection*{Categories and spaces}

\begin{center}
\small
\SetArrayStretch{1.15}
\begin{tabular}{@{}>{\raggedright\arraybackslash}p{0.24\textwidth}>{\raggedright\arraybackslash}p{0.72\textwidth}@{}}
\hline
\rule{0pt}{2.4ex}\textbf{Symbol} & \textbf{Meaning}\\[.2em]
\hline
\rule{0pt}{3.0ex}$\Spa$, $\CatInf$, $\PSh(\cC)$ & $\infty$-categories of small spaces and of small $\infty$-categories, presheaves $\Fun(\cC^{\op},\Spa)$ on an essentially small $\cC$ (\lk{notation.1.1.2}{Notation\nobreakspace 1.1.2\null })\\[.2em]
$\Catn{n}$, $\fCatn{n}$, $\Gaunt_n$ & $(\infty,n)$-categories, flagged $(\infty,n)$-categories (\lk{definition.2.4.3}{Definition\nobreakspace 2.4.3\null }), gaunt strict $n$-categories (\lk{definition.1.1.11}{Definition\nobreakspace 1.1.11\null })\\[.2em]
$\Cpd_n$, $\Cpd_n^{\mathrm{paste}}$, $\Free_n$ & $n$-computads (\lk{definition.2.1.2}{Definition\nobreakspace 2.1.2\null }), pasting computads (\lk{definition.6.1.1}{Definition\nobreakspace 6.1.1\null }), free $(\infty,n)$-categories\\[.2em]
$\Pol_n$, $\Pol_n^{\mathrm{htpy}}$ & strict $n$-polygraphs, homotopy $n$-polygraphs (\lk{definition.6.1.8}{Definition\nobreakspace 6.1.8\null })\\[.2em]
$\Mol_n$, $\Mol_n^+$, $\Atom_n$ & $n$-molecules (\lk{definition.3.1.1}{Definition\nobreakspace 3.1.1\null }), molecules with occurrences (\lk{theorem.7.1.41}{Theorem\nobreakspace 7.1.41\null }), atomic computads (\lk{definition.3.3.2}{Definition\nobreakspace 3.3.2\null })\\[.2em]
$\Act$, $\Inert$ & active and inert classes and wide subcategories in $\Catn{n}$ (\lk{proposition.1.2.15}{Proposition\nobreakspace 1.2.15\null }), in $\Mol_n^+$ and $\PastR[+]{n}$ (\lk{theorem.19.7.2}{Theorem\nobreakspace 19.7.2\null }), and in $\Mol_\omega^+$ and $\PastR[+]{\omega}$ (\lk{proposition.25.2.7}{Proposition\nobreakspace 25.2.7\null })\\[.2em]
$\PLStrat$ & conically-PL stratified spaces and stratified PL maps (\lk{definition.11.2.26}{Definition\nobreakspace 11.2.26\null })\\[.2em]
$\PastR{n}$, $\PastR[+]{n}$ & simplicial spaces of compact and escaping pasting diagrams (\lk{definition.13.9.5}{Definition\nobreakspace 13.9.5\null })\\[.2em]
$\ArrayR{n}_k$, $\Nest_n$, $\NestR{n}$ & moving arrays (\lk{theorem.14.5.11}{Theorem\nobreakspace 14.5.11\null }), nested occurrences (\lk{theorem.7.1.41}{Theorem\nobreakspace 7.1.41\null }), nested collared boxes (\lk{theorem.17.3.20}{Theorem\nobreakspace 17.3.20\null })\\[.2em]
$\Seg(\cC)$, $\Shv^{\mathrm{cbl}}(\R^n,Y)$ & Segal presheaves (\lk{definition.5.1.5}{Definition\nobreakspace 5.1.5\null }, \lk{definition.5.3.1}{Definition\nobreakspace 5.3.1\null }, \lk{definition.20.1.16}{Definition\nobreakspace 20.1.16\null }), constructible sheaves (\lk{corollary.20.7.8}{Corollary\nobreakspace 20.7.8\null })\\[.2em]
$\Res_{\Luniv}$, $\Res_{\mathrm{loc}}$ & roofs over an $(\infty,n)$-category (\lk{definition.10.1.3}{Definition\nobreakspace 10.1.3\null }), localization presentations of a molecule (\lk{definition.10.3.1}{Definition\nobreakspace 10.3.1\null })\\[.2em]
$\Conf_k$, $\operatorname{UConf}$, $\Br_k$ & ordered and unordered configuration spaces (\lk{proposition.21.1.11}{Proposition\nobreakspace 21.1.11\null }), braid group on $k$ strands\\
\hline
\end{tabular}
\end{center}

\subsection*{Functors and invariants}

\begin{center}
\small
\SetArrayStretch{1.15}
\begin{tabular}{@{}>{\raggedright\arraybackslash}p{0.24\textwidth}>{\raggedright\arraybackslash}p{0.72\textwidth}@{}}
\hline
\rule{0pt}{2.4ex}\textbf{Symbol} & \textbf{Meaning}\\[.2em]
\hline
\rule{0pt}{3.0ex}$\Free$, $U$, $\Tmon{n}=U_n\Free$ & free $(\infty,n)$-category functor (\lk{definition.2.1.2}{Definition\nobreakspace 2.1.2\null }), forgetful functors, including its right adjoint $U_n$ (\lk{proposition.2.7.2}{Proposition\nobreakspace 2.7.2\null }), free-category monad on $\Cpd_n$ (\lk{notation.2.7.5}{Notation\nobreakspace 2.7.5\null })\\[.2em]
$\Gen$, $\Supp$, $\At$, $\Cone$ & generating computad (\lk{theorem.2.6.2}{Theorem\nobreakspace 2.6.2\null }), active--inert support (\lk{definition.1.3.1}{Definition\nobreakspace 1.3.1\null }), atom on a profile (\lk{definition.3.3.1}{Definition\nobreakspace 3.3.1\null }), geometric cone (\lk{proposition.16.1.5}{Proposition\nobreakspace 16.1.5\null })\\[.2em]
$\partial_j^\epsilon$, $\sigma_j^\epsilon$, $g^!$ & signed globular face functors (\lk{definition.3.1.10}{Definition\nobreakspace 3.1.10\null }), globular face inclusions $c_j\to c_k$ (\lk{notation.1.1.26}{Notation\nobreakspace 1.1.26\null }), molecule restriction (\lk{definition.3.1.4}{Definition\nobreakspace 3.1.4\null })\\[.2em]
$\Occ$, $\Stair$, $\NecOp$, $\Flag$ & space of occurrences (\lk{definition.7.1.21}{Definition\nobreakspace 7.1.21\null }), staircase construction (\lk{construction.7.1.33}{Construction\nobreakspace 7.1.33\null }), active-necklace functor (\lk{definition.8.3.6}{Definition\nobreakspace 8.3.6\null }, \lk{proposition.8.3.14}{Proposition\nobreakspace 8.3.14\null }), Flagged--Segal Equivalence (\lk{theorem.5.3.28}{Theorem\nobreakspace 5.3.28\null })\\[.2em]
$\Win$, $\Str$, $\Exit$, $\mol$ & atomic windows (\lk{theorem.20.2.5}{Theorem\nobreakspace 20.2.5\null }), strata (\lk{notation.13.7.2}{Notation\nobreakspace 13.7.2\null }, \lk{definition.20.6.6}{Definition\nobreakspace 20.6.6\null }), exit-path $\infty$-category (\lk{theorem.20.6.12}{Theorem\nobreakspace 20.6.12\null }), moduli equivalence (\lk{theorem.15.4.2}{Theorem\nobreakspace 15.4.2\null }, \lk{theorem.19.7.2}{Theorem\nobreakspace 19.7.2\null })\\[.2em]
$F(A)_{S\textup{-inv}}$, $\Face_n$, $\dimeff$, $Z(\cC)$ & elements of $F(A)$ that invert the generators in $S$ (\lk{definition.10.2.9}{Definition\nobreakspace 10.2.9\null }), proper-face poset of $c_n$ (\lk{notation.1.1.26}{Notation\nobreakspace 1.1.26\null }), effective dimension (largest $m\geq1$ with $\Gen_m\neq\varnothing$, or $0$, \lk{definition.23.1.7}{Definition\nobreakspace 23.1.7\null }), centre $\Aut(\id_{\cC})$\\
\hline
\end{tabular}
\end{center}

\section*{Indexing, operations, and reserved symbols}

\begin{itemize}
  \item \emph{Subscripts, arguments, and stabilization.}
    A subscript on a category or operator gives ambient dimension ($\Mol_n$, $\Cpd_n$), generator dimension or stratum codimension $k$ ($\Gen_k$, $\Win_k$, $\Str_k$), or composition direction $i$ ($\circ_i$).
    The subscript $\omega$ denotes the limit along the truncations for $\Catn{\omega}$ and $\fCatn{\omega}$, and the filtered colimit along identity extension or stabilization for $\Mol_\omega^+$ and $\PastR[+]{\omega}$.
    An argument names a base object ($\Mol(D)$, $\PastR{n}$); $\partial$ denotes boundary profiles ($\partial\Mol_n=\Mol(\partial c_n)$, $\partial\PastR{n}$); an underline denotes the full subcategory of underlying categories in $\Catn{n}$ ($\underline{\Mol}_n$).
    A trailing subscript gives simplicial degree, with $\cC_k=\Fun([k],\cC)^{\simeq}$; brackets $[a,b]$ give bisimplicial bidegrees ($\Nest_n[a,b]$, $\NestR{n}[a,b]$); $X_{\leq k}$ denotes the $k$-skeleton of a computad or polygraph and the maximal $(\infty,k)$-subcategory of an $(\infty,n)$-category.
  \item \emph{Geometric counterparts.}
    Where the two sides of \lk{table.0.3}{Table\nobreakspace I.3\null } share a letter, we write $\mathsf X_n$ in algebra and $\mathsf X(\FlagR{n})$ in geometry, as in $\Theta_n$ and $\Theta(\FlagR{n})$.
    Here $\FlagR{n}$ is $\R^n$ with its coordinate flag $\last_d\colon\R^n\to\R^d$ ($0\leq d\leq n$, projection onto the last $d$ coordinates).
  \item \emph{Superscripts and operations.}
    Superscripts denote occurrences or escape (${}^{+}$), maximal subgroupoids (${}^{\simeq}$), opposites (${}^{\op}$), active and inert wide subcategories (${}^{\Act}$, ${}^{\Inert}$), $k$-cell reversals (${}^{\opd{k}}$ for $1\leq k\leq n$; ${}^{\opd{S}}$ for $S\subseteq\{1,\ldots,n\}$), precomposition (${}^{*}$), and underlying strict polygraphs (${}^{\mathrm{str}}$); plain exponents denote powers ($\walkingid^j\colon c_k\actto c_{k-j}$).
    Restriction along a structural functor is written $F|_{\Theta_n}$ and right Kan extension $\Ran_{\Theta_n}$.
    The bars $\abs{-}$ denote geometric realization on simplicial sets or spaces and groupoid completion on higher categories, distinguished by context.
  \item \emph{Universal objects, reflectors, and products.}
    Terminal $(\infty,n)$-category $\{\bullet\}$; terminal computad $U_n(\{\bullet\})$; universal free category $\Univ{n}$; universal chains $\UChain{n}{k}=(\Free U_n)^{k+1}(\{\bullet\})$; reflectors $\Lseg$ (Segalification) and $\Luniv$ (univalent completion).
    The lax Gray tensor product is $\otimes$, decorated as $\otimes^{\mathrm{geo}}$, $\otimes^{\mathrm{alg}}$, $\otimes^{\mathrm{Cam}}$, and $\otimes_{\mathrm{Day}}$ (Day convolution) when structures are compared (\lk{convention.25.1.1}{Convention\nobreakspace 25.1.1\null }).
  \item \emph{Arrows and inclusions.}
    Active morphisms $A\actto B$, inert morphisms $A\inertto B$, fully faithful functors $A\hookrightarrow B$, and strict interior box inclusions $B_0\boxin B_1$ ($B_0\subseteq\operatorname{int}(B_1)$, \lk{definition.17.1.1}{Definition\nobreakspace 17.1.1\null }).
    Non-full subcategory inclusions are written $\to$ rather than $\hookrightarrow$, as in $\Mol_n\simeq(\Mol_n^+)^{\Act}\to\Mol_n^+$ for $n\geq1$.
  \item \emph{Reserved symbols and attachments.}
    Unless a chapter says otherwise, the following symbols have fixed meanings throughout the monograph: $c_k$ ($k$-globe, boundary $\partial c_k$, geometric counterpart $\GlobeR{k}{n}$), $\walkingid$ (walking unit), $\nabla_{i,k}$ (walking binary composition), $\mathsf b_n$ (walking scalar $n$-cell), $\Bdeloop{n}\angles{E}$ (free $n$-fold delooping), $\Theta_n$ (Joyal's category), $\Delta$ (simplex category), $\DSt{k}$ (standardly stratified $k$-simplex), $\square^q=c_1^{\otimes q}$ (Gray cubes), $\Pasc_m$ (Pascal matrix, \lk{definition.24.2.19}{Definition\nobreakspace 24.2.19\null }), $\gamma$ (generator evaluation), $\Sigma$ (suspension), $\yo$ (Yoneda embeddings), $\rho_n$ and $\rho_\omega$ (realization to underlying categories), and $r_k$ ($k$th coordinate reflection).
    Two symbols have several meanings: $S_n$ denotes the walking units and binary compositions in Part~I (\lk{definition.1.2.11}{Definition\nobreakspace 1.2.11\null }) and the stabilization inclusions into $\PastR[+]{\omega}$ and $\Mol_\omega^+$ in Part~IV (\lk{notation.24.5.4}{Notation\nobreakspace 24.5.4\null }, \lk{proposition.25.2.3}{Proposition\nobreakspace 25.2.3\null }), while $\varepsilon$ denotes the counit of $\Free\dashv U_n$ in algebra and positive cut or collar tolerances in geometry.
    For $\pi\colon E\to\Map(\partial c_k,B)$, $B[\pi]=B\amalg_{E\times\partial c_k}(E\times c_k)$ attaches $E$ along $\pi$.
\end{itemize}

\section*{Standing conventions}

\begin{itemize}
  \item \emph{Universes and $\infty$-categories.}
    We fix three Grothendieck universes $\mathcal U_0\in\mathcal U_1\in\mathcal U_2$ (small, large, very large, \lk{convention.1.1.1}{Convention\nobreakspace 1.1.1\null }).
    Every limit, colimit, fibre product, fibre, and mapping space in $\Spa$, $\CatInf$, and $\Catn{n}$ is $\infty$-categorical unless explicitly qualified as strict.
  \item \emph{Codimension versus dimension of strata.}
    In a compact pasting diagram on $\FlagR{n}$, a $k$-cell corresponds to a stratum of codimension $k$ (relative spatial dimension $n-k$, \lk{convention.13.7.1}{Convention\nobreakspace 13.7.1\null }).
    \lk{chapter.13}{Chapter\nobreakspace 13\null } and \lk{chapter.16}{Chapter\nobreakspace 16\null } write $\Str^c(Y)$ for the codimension-$c$ locus.
    From \lk{chapter.20}{Chapter\nobreakspace 20\null } onward, we chiefly write lower indices $\Str_k(Y)$ once the Exit-Path Theorem identifies codimension-$k$ strata with $k$-generators $\Gen_k(\mol Y)$.
  \item \emph{Terminology.}
    \emph{Flagged} is categorical ($\fCatn{n}\simeq\Seg(\Theta_n)$), whereas \emph{flagged-stratified} is geometric ($\FlagR{n}$ and families on it).
    \emph{Computad} denotes the $\infty$-categorical notion with spaces of generators, whereas \emph{polygraph} denotes the strict set-valued notion.
    A strict $n$-category is \emph{gaunt} if its only invertible positive-dimensional cells are identities, and an $(\infty,n)$-category is gaunt if it is equivalent to a gaunt strict $n$-category.
  \item \emph{Model independence.}
    We isolate the arguments that depend on a model of $(\infty,n)$-categories.
    \lk{section.A.14}{Section\nobreakspace A.14\null } lists them, and the start of \lk{chapter.2}{Chapter\nobreakspace 2\null } lists those of Part~I.
    The main ones are the bisimplicial exit construction in \lk{section.20.4}{Section\nobreakspace 20.4\null } and the array argument of \lk{section*.1911}{Proof of\space Lemma\nobreakspace 14.9.13\null }, which uses reduced $n$-fold Segal spaces.
    External results are restated in our notation in \lk{appendix.A}{Appendix\nobreakspace A\null } or in the chapter that uses them.
\end{itemize}
\endgroup 
\mainmatter

\part{Computads, Atoms, and Molecules}
\begingroup 
\nn{}

\chapter{Active and inert functors}\label{chap:cells}

Inert functors are the functors right orthogonal to the units $\walkingid$ and walking compositions $\nabla_{i,k}$ of globes (\lk{definition.1.2.11}{Definition\nobreakspace 1.2.11\null }), and active functors are their left orthogonals.
Together they form a factorization system $(\Act,\Inert)$ on $\Catn{n}$ (\lk{proposition.1.2.15}{Proposition\nobreakspace 1.2.15\null }).
Inertness is detected by the $n$ top-dimensional walking compositions $\nabla_{i,n}$ alone (\lk{proposition.1.2.14}{Proposition\nobreakspace 1.2.14\null }).
The factorization of a functor $x$ is its support $X\actto\Supp(x)\inertto C$, unique up to contractible choice (\lk{definition.1.3.1}{Definition\nobreakspace 1.3.1\null }).
If $C$ is a space, the support of $x$ is $X\actto\abs{X}\inertto C$ (\lk{proposition.1.3.6}{Proposition\nobreakspace 1.3.6\null }).
On $\Delta$, the support is the factorization into an endpoint-preserving map followed by an interval inclusion (\lk{proposition.1.3.9}{Proposition\nobreakspace 1.3.9\null }).
An $(\infty,1)$-functor is inert if and only if its Segal nerve is cartesian on endpoint-preserving maps (\lk{proposition.1.3.10}{Proposition\nobreakspace 1.3.10\null }).
In arbitrary dimension, inert functors agree with Loubaton's discrete Conduch\'e functors (\lk{proposition.1.3.13}{Proposition\nobreakspace 1.3.13\null }).

This chapter relies on \lk{section.A.1}{Section\nobreakspace A.1\null } and \lk{section.A.3}{Section\nobreakspace A.3\null } of the literature appendix.
The results that we need on orthogonality and factorization systems are stated in \lk{section.1.2}{Section\nobreakspace 1.2\null }.

\section{Higher categories and globes}\label{sec:cells-globes}

\begin{convention}[Universes and $\infty$-categories]
\label{conv:cells-universes}
Fix three Grothendieck universes $\mathcal U_0\in\mathcal U_1\in\mathcal U_2$.
A set is \emph{small} if it belongs to $\mathcal U_0$, \emph{large} if it belongs to $\mathcal U_1$, and \emph{very large} if it belongs to $\mathcal U_2$.
The term \emph{$\infty$-category} means $(\infty,1)$-category; all limits, colimits, mapping spaces, functor categories, slices, and adjunctions are taken in this sense.
\end{convention}

\begin{notation}[Categories of $\infty$-categories and spaces]
\label{not:pasting-categories}
Write $\CatInf$ for the large $\infty$-category of small $\infty$-categories and $\widehat{\Cat}_\infty$ for the very large $\infty$-category of large $\infty$-categories (\lk{convention.1.1.1}{Convention\nobreakspace 1.1.1\null }).
Write $\Spa$ for the large $\infty$-category of small spaces and $\widehat{\Spa}$ for the very large $\infty$-category of large spaces, identifying $\Spa\hookrightarrow\widehat{\Spa}$ with the full subcategory of essentially small spaces.
For a large $\infty$-category $\cC$, its presheaf $\infty$-category is $\Fun(\cC^{\op},\widehat{\Spa})$.
For an essentially small $\infty$-category $\cC$, write $\PSh(\cC)=\Fun(\cC^{\op},\Spa)$.
Write $\ast$ for a terminal space in $\Spa$, $\{\bullet\}$ for a terminal object of $\Catn{n}$, $[m]=\{0<\cdots<m\}$, $\Fun(\cC,\cD)$ for the functor $\infty$-category, $\cC^{\simeq}$ for the maximal subgroupoid of $\cC$, and $\cC_k=\Fun([k],\cC)^{\simeq}$.
\end{notation}

\begin{notation}[Fibres, components, and images of spaces]
\label{not:cells-spaces}
A point of a fibre product of spaces $A\times_SA'$ is a triple $(a,a',p)$ with $p$ a path in $S$ from the image of $a$ to the image of $a'$.
For a map of spaces $f\colon A\to X$ and a point $x\in X$, write $\fib_x(f)=A\times_X\{x\}$.
A \emph{union of components} of $X\in\Spa$ is the full subspace on a subset of $\pi_0X$, and $\im(f)\subseteq X$ denotes the union of the components meeting $f(A)$.
\end{notation}

\begin{definition}[Monomorphisms]
\label{def:cells-monomorphism}
A \emph{monomorphism} in an $\infty$-category is a $(-1)$-truncated morphism in the sense of \cite[{Definition~4.7.2.1, \href{https://kerodon.net/tag/05F9}{Tag\nobreakspace 05F9}}]{Lur18}.
\end{definition}

\begin{lemma}[Monomorphisms of spaces]
\label{lem:cells-space-monomorphisms}
A map of spaces $f\colon A\to X$ is a monomorphism (\lk{definition.1.1.4}{Definition\nobreakspace 1.1.4\null }) if and only if for every $x\in X$, the fibre $\fib_x(f)$ is empty or contractible, equivalently if and only if $f$ is an equivalence onto a union of components of $X$ (\lk{notation.1.1.3}{Notation\nobreakspace 1.1.3\null }).
\end{lemma}
\begin{proof}[prf:cells-space-monomorphisms]
By \cite[{Corollary~7.6.2.27, \href{https://kerodon.net/tag/05FT}{Tag\nobreakspace 05FT}}]{Lur18} and \cite[{Corollary~3.5.9.12, \href{https://kerodon.net/tag/056B}{Tag\nobreakspace 056B}}]{Lur18}, $f\colon A\to X$ is $(-1)$-truncated if and only if its diagonal $A\to A\times_X A$ is an equivalence, equivalently if and only if for every $x\in X$ the fibre $\fib_x(f)$ is $(-1)$-truncated, meaning empty or contractible.
Because $\fib_x(f)$ depends up to equivalence only on the path component of $x\in X$, this holds if and only if $f$ induces an equivalence onto the union of components of $X$ whose fibres are contractible \cite[{Corollary~5.1.6.4, \href{https://kerodon.net/tag/01VE}{Tag\nobreakspace 01VE}}]{Lur18}.
\end{proof}

\begin{lemma}[Pushouts of discrete spaces along injections]
\label{lem:cells-discrete-pushouts}
Let $i\colon K\hookrightarrow L$ be an injection of sets and let $f\colon K\to M$ be a map of sets.
Regard sets as discrete spaces in $\Spa$.
Then the set-theoretic pushout $L\amalg_K M$ is a pushout in $\Spa$.
\end{lemma}
\begin{proof}[prf:cells-discrete-pushouts]
Set $L'=L\setminus i(K)$, so that $L\cong K\amalg L'$ and $L\amalg_K M\cong M\amalg L'$ in $\Set$.
Because a set $S$ viewed as a discrete space in $\Spa$ is the coproduct $\coprod_{s\in S}\ast$, these decompositions hold as coproducts in $\Spa$.
For every space $T\in\Spa$, we obtain the natural equivalences
\begin{equations*}[rL]
  \Map_{\Spa}(M,T)\mathop{\times}_{\Map_{\Spa}(K,T)}\Map_{\Spa}(K\amalg L',T)
  &\simeq\Map_{\Spa}(M,T)\mathop{\times}_{\Map_{\Spa}(K,T)}\bigl(\Map_{\Spa}(K,T)\times\Map_{\Spa}(L',T)\bigr)\\
  &\simeq\Map_{\Spa}(M\amalg L',T).
\end{equations*}
By Yoneda \cite[{Theorem~8.3.3.13, \href{https://kerodon.net/tag/03NJ}{Tag\nobreakspace 03NJ}}]{Lur18}, $M\amalg L'\cong L\amalg_K M$ is the pushout of $i$ along $f$ in $\Spa$.
\end{proof}

\begin{convention}[A theory of $(\infty,n)$-categories]
\label{conv:cells-theory-n-categories}
For $n\geq0$, let $\Catn{n}$ be the $\infty$-category underlying a theory of $(\infty,n)$-categories in the sense of \cite[{\S7}]{BSP21}, with $\Catn{0}=\Spa$.
In particular, $\Catn{n}$ is large and presentable, and it comes with a fully faithful functor from compact gaunt strict $n$-categories.
In the axioms, the family $D$ of \cite[{Notation~6.5 and \S7}]{BSP21} is indexed by $0\leq k<n$, the range in which the $k$-fold suspension of $[3]$ is a strict $n$-category.
Objects of $\Catn{n}$ are \emph{categories}, morphisms are \emph{functors}, and $\Map(C,D)$ is the mapping space in $\Catn{n}$.
\end{convention}

\begin{notation}[Tensors by spaces]
\label{not:cells-space-tensors}
For $E\in\Spa$ and $A\in\Catn{n}$, write $E\times A\in\Catn{n}$ for the colimit of the constant diagram $E\to\Catn{n}$ with value $A$.
\end{notation}

\begin{lemma}[Tensors by spaces are left adjoint to mapping spaces]
\label{lem:cells-space-tensor-adjunction}
For every $A\in\Catn{n}$, the functor $(-)\times A\colon\Spa\to\Catn{n}$ of \lk{notation.1.1.8}{Notation\nobreakspace 1.1.8\null } is left adjoint to $\Map(A,-)\colon\Catn{n}\to\Spa$; for all $E\in\Spa$ and $D\in\Catn{n}$, there is a natural equivalence
\[
  \Map(E\times A,D)\simeq\Map_{\Spa}\bigl(E,\Map(A,D)\bigr).
\]
\end{lemma}
\begin{proof}[prf:cells-space-tensor-adjunction]
By \cite[{Definition~7.1.2.1, \href{https://kerodon.net/tag/03EY}{Tag\nobreakspace 03EY}}]{Lur18} and \cite[{Remark~7.1.2.6, \href{https://kerodon.net/tag/03F3}{Tag\nobreakspace 03F3}}]{Lur18}, mapping out of the colimit of the constant diagram $E\to\Catn{n}$ with value $A$ yields the natural equivalence $\Map(E\times A,D)\simeq\Map_{\Spa}(E,\Map(A,D))$, which gives the adjunction $(-)\times A\dashv\Map(A,-)$ by \cite[{dual of Corollary~6.2.6.2, \href{https://kerodon.net/tag/02J9}{Tag\nobreakspace 02J9}}]{Lur18}.
\end{proof}

\begin{notation}[Strict globes and their structure maps]
\label{not:pasting-globes}
Let $n\geq0$.
For $0\leq k\leq n$, let $c_k$ be the \emph{$k$-globe}: the strict $k$-category $C_k$ of \cite[{Example~2.5}]{BSP21}, regarded as a strict $n$-category.
A $j$-cell of a strict $n$-category $A$ is a strict functor $c_j\to A$.
For $0\leq i<k\leq n$, let
\[
  \sigma_i^-,\sigma_i^+\colon c_i\longrightarrow c_k
\]
be the $i$-dimensional source and target of $\id_{c_k}$.
For $1\leq k\leq n$, let $\walkingid\colon c_k\to c_{k-1}$ be the \emph{unit}, the identity $k$-cell of $\id_{c_{k-1}}$.
For $0\leq\ell\leq k\leq n$, let $\walkingid^{\ell}\colon c_k\to c_{k-\ell}$ be its $\ell$-fold composite, with $\walkingid^{0}=\id_{c_k}$.
For $0\leq i<k\leq n$, let $c_k\amalg_{c_i}c_k$ be the pushout of strict $n$-categories
\[
  \dg{14}{104.76337pt}{35.46304pt}{27.86539pt}
\]
let $\nabla_{i,k}\colon c_k\to c_k\amalg_{c_i}c_k$ be the \emph{walking $i$-composition} $\mathrm{in}_2\circ_i\mathrm{in}_1$, and define the retractions
\[
  r_{i,k}^+=(\id_{c_k},\,\sigma_i^+\walkingid^{k-i}),
  \qquad
  r_{i,k}^-=(\sigma_i^-\walkingid^{k-i},\,\id_{c_k})\colon
  c_k\amalg_{c_i}c_k\longrightarrow c_k.
\]
For $n\geq1$ and a strict $(n-1)$-category $B$, write $\Sigma(B)$ for the \emph{strict suspension} of $B$ \cite[{Example~2.5 and Notation~2.6}]{BSP21}, the strict $n$-category with object set $\ob(\Sigma(B))=\{0,1\}$ and hom-categories
\[
  \Hom_{\Sigma(B)}(0,1)=B,\qquad
  \Hom_{\Sigma(B)}(1,0)=\varnothing,\qquad
  \Hom_{\Sigma(B)}(0,0)=\Hom_{\Sigma(B)}(1,1)=c_0.
\]
\end{notation}

\begin{definition}[Gaunt strict $n$-categories]
\label{def:cells-gaunt}
Let $n\geq0$, and write $\StrCat_n$ for the ordinary category of small strict $n$-categories.
A strict $n$-category is \emph{gaunt} if for every $1\leq k\leq n$, its only invertible $k$-cells are identities.
Write $\Gaunt_n\hookrightarrow\StrCat_n$ for the full subcategory of gaunt strict $n$-categories.
\end{definition}

\begin{notation}[Joyal's category $\Theta_n$]
\label{not:cells-theta}
Let $\Theta_n$ be Joyal's category, regarded as a full subcategory of gaunt strict $n$-categories \cite[{\S6}]{BSP21}; its objects are \emph{globular sums}.
By \lk{proposition.A.3.15}{Proposition\nobreakspace A.3.15\null }, $\Theta_0=\ast$, $\Theta_1=\Delta$, and $\Theta_n=\Delta\wr\Theta_{n-1}$ for $n\geq1$, with fully faithful inclusions $\Theta_k\hookrightarrow\Theta_n$ for $0\leq k\leq n$.
For $n\geq1$, the \emph{suspension} on $\Theta$ is the functor
\[
  \Sigma\colon\Theta_{n-1}\longrightarrow\Theta_n,\qquad u\longmapsto([1];u).
\]
\end{notation}

\subsection{The complete Segal model}
\label{subsec:cells-segal-model}

This subsection fixes the reduced complete $n$-fold Segal model of $\Catn{n}$ and computes the strict nerves of globes and suspensions.
It supplies the model used in \lk{proposition.1.1.21}{Proposition\nobreakspace 1.1.21\null }, \lk{lemma.1.1.23}{Lemma\nobreakspace 1.1.23\null }, \lk{proposition.1.1.24}{Proposition\nobreakspace 1.1.24\null }, \lk{lemma.1.1.27}{Lemma\nobreakspace 1.1.27\null }, and \lk{proposition.1.1.28}{Proposition\nobreakspace 1.1.28\null }.
The attachment calculus in \lk{chapter.2}{Chapter\nobreakspace 2\null } also uses this model.

\begin{definition}[Reduced complete $n$-fold Segal spaces]
\label{def:cells-complete-segal}
Let $n\geq0$.
An $n$-fold simplicial space $X\colon(\Delta^{\op})^n\to\Spa$ is \emph{reduced} if for every $1\leq i<n$, its restriction to $m_i=0$ is constant in $m_{i+1},\ldots,m_n$.
It is \emph{Segal} if every one-variable simplicial row of $X$ is a Segal space.
A reduced Segal $n$-fold simplicial space $X$ is \emph{complete} if for every $1\leq i\leq n$ and all $m_1,\ldots,m_{i-1}\geq0$, the row $[m]\mapsto X_{m_1,\ldots,m_{i-1},m,0,\ldots,0}$ is a complete Segal space.
\end{definition}

\begin{remark}[Recursive formulation of complete $n$-fold Segal spaces]
\label{rem:cells-complete-segal-unwind}
Since $([0],\ldots,[0])$ is initial in $(\Delta^{\op})^r$, the conditions of \lk{definition.1.1.13}{Definition\nobreakspace 1.1.13\null } unwind the recursive definition of $n$-fold complete Segal spaces in \cite[{Definition~14.1}]{BSP21}.
\end{remark}

\begin{definition}[Strict $n$-fold nerves]
\label{def:cells-strict-nerve}
For a strict $n$-category $A$, its \emph{strict $n$-fold nerve} $\nu(A)\colon(\Delta^{\op})^n\to\Set$ is defined recursively on $n\geq0$, as a product-preserving functor of $A$.
For $n=0$, $\nu(A)=A$.
For $n\geq1$ and fixed $\mathbf m'$, the simplicial set $\nu(A)_{\bullet,\mathbf m'}$ is the nerve of the ordinary category with object set $\ob(A)$ and hom-sets $\nu(\Hom_A(x,y))_{\mathbf m'}$, whose units and composition are obtained by applying $\nu(-)_{\mathbf m'}$ to those of $A$.
That is, $\nu(A)_{0,\mathbf m'}=\ob(A)$ and
\[
  \nu(A)_{m_1,\mathbf m'}
  =\coprod_{x_0,\ldots,x_{m_1}\in\ob(A)}\prod_{s=1}^{m_1}\nu\bigl(\Hom_A(x_{s-1},x_s)\bigr)_{\mathbf m'}
  \qquad(m_1\geq1).
\]
By recursion, the operators in $\mathbf m'$ act on the hom-sets and fix the objects, and strict functors act on both.
\end{definition}

\begin{convention}[The reduced complete Segal nerve]
\label{conv:cells-segal-nerve}
For every $n\geq0$, we fix a fully faithful nerve functor $N_n\colon\Catn{n}\hookrightarrow\Fun((\Delta^{\op})^n,\Spa)$ as in \lk{theorem.A.3.6}{Theorem\nobreakspace A.3.6\null }.
\end{convention}

\begin{notation}[Multisimplicial sets and external products]
\label{not:cells-multisimplicial-sets}
For every integer $d\geq0$, write $\sSet_d=\Fun((\Delta^{\op})^d,\Set)$, with $\sSet_0=\Set$ and $\sSet_1=\sSet$.
For $p,q\geq0$, $X\in\sSet_p$, and $Y\in\sSet_q$, their \emph{external product} $X\boxtimes Y\in\sSet_{p+q}$ is defined by $(X\boxtimes Y)_{\mathbf a,\mathbf b}=X_{\mathbf a}\times Y_{\mathbf b}$.
For morphisms $f\colon X\to X'$ in $\sSet_p$ and $g\colon Y\to Y'$ in $\sSet_q$, their \emph{pushout-product} in $\sSet_{p+q}$ is the induced map
\[
  f\mathbin{\square} g\colon
  (X'\boxtimes Y)\mathop{\amalg}_{X\boxtimes Y}(X\boxtimes Y')
  \longrightarrow X'\boxtimes Y'.
\]
\end{notation}

\begin{definition}[Simplicial suspension]
\label{def:cells-simplicial-suspension}
Let $\partial_1^\square\colon\partial\Delta^1\hookrightarrow\Delta^1$ be the inclusion of the constant simplicial set $\partial\Delta^1=\{\const_0,\const_1\}$ into $\Delta^1=\Hom_\Delta(-,[1])$.
For every $m\geq0$ and every $1\leq r\leq m$, write $\mathrm{st}_r\colon[m]\twoheadrightarrow[1]$ for the surjection defined by $\mathrm{st}_r(a)=0$ for $a<r$ and $\mathrm{st}_r(a)=1$ for $a\geq r$.
For every $d\geq1$, the \emph{simplicial suspension} of a $(d-1)$-fold simplicial space $X$ is the $d$-fold simplicial space $\Sigma^\Delta(X)$ given by the pointwise pushout
\begin{equation}\label{eq:cpd-suspension-pushout}
  \dg{15}{148.33296pt}{28.67233pt}{28.64587pt}
\end{equation}
where $\ast$ is the terminal $(d-1)$-fold simplicial space and the external products are taken degreewise.
For $X\in\sSet_{d-1}$ viewed as a discrete simplicial space (\lk{notation.1.1.17}{Notation\nobreakspace 1.1.17\null }), this pushout is computed in sets (\lk{lemma.1.1.6}{Lemma\nobreakspace 1.1.6\null }).
Thus $\Sigma^\Delta$ also defines a functor $\sSet_{d-1}\to\sSet_d$.
\end{definition}

\begin{lemma}[Nerve of a strict suspension]
\label{lem:cells-strict-suspension-nerve}
Let $n\geq1$.
\begin{enumerate}[label=\textup{(\roman*)}]
  \item\ilb{item:cells-strict-suspension-nerve-delta1}
    For every $m\geq0$, $\Delta^1_m=\partial\Delta^1_m\amalg\{\mathrm{st}_1,\ldots,\mathrm{st}_m\}$ (\lk{definition.1.1.18}{Definition\nobreakspace 1.1.18\null }).
    For every morphism $\theta\colon[a]\to[b]$ in $\Delta$, $\theta^*$ fixes $\const_0$ and $\const_1$, and for every $1\leq r\leq b$,
    \begin{equation}\label{eq:cpd-delta1-action}
      \theta^*(\mathrm{st}_r)=
      \left\{\begin{equations*}[l'l][t]
        \mathrm{st}_t, & \text{if }\theta(t-1)<r\leq\theta(t)\text{ for the unique }t\in\{1,\ldots,a\},\\
        \const_1, & \text{if }r\leq\theta(0),\\
        \const_0, & \text{if }r>\theta(a).
      \end{equations*}\right.
    \end{equation}
  \item\ilb{item:cells-strict-suspension-nerve-iso}
    For every $X\in\sSet_{n-1}$ and every $([m_1],\mathbf m')\in\Delta^{\op}\times(\Delta^{\op})^{n-1}$, there is a bijection, natural in $X$ and $\mathbf m'$,
    \[
      \Sigma^\Delta(X)_{m_1,\mathbf m'}
      \cong\{0,1\}\amalg\coprod_{r=1}^{m_1}X_{\mathbf m'}.
    \]
    For every strict $(n-1)$-category $B$ with strict suspension $\Sigma(B)$ (\lk{notation.1.1.10}{Notation\nobreakspace 1.1.10\null }), there is an isomorphism in $\sSet_n$, natural in $B$,
    \[
      \nu\bigl(\Sigma(B)\bigr)\cong\Sigma^\Delta\bigl(\nu(B)\bigr).
    \]
\end{enumerate}
\end{lemma}
\begin{proof}[prf:cells-strict-suspension-nerve]
\emph{Assertion~\lk{section*.46}{\textup{{\textup  {(i)}}\null }}.}
A monotone map $x\colon[m]\to[1]$ is either constant ($\const_0$ or $\const_1$) or jumps from $0$ to $1$ at a unique $r\in\{1,\ldots,m\}$, in which case $x=\mathrm{st}_r$.
Let $\theta\colon[a]\to[b]$ in $\Delta$.
Precomposition fixes $\const_0$ and $\const_1$.
For every $1\leq r\leq b$ and every $i\in[a]$, we have $(\mathrm{st}_r\circ\theta)(i)=0$ if and only if $\theta(i)<r$, which yields \lk{equation.1.2}{Equation\nobreakspace 1.2\null }.

\emph{Assertion~\lk{section*.47}{\textup{{\textup  {(ii)}}\null }}.}
Evaluating the pointwise pushout \lk{equation.1.1}{Equation\nobreakspace 1.1\null } at $([m_1],\mathbf m')\in\Delta^{\op}\times(\Delta^{\op})^{n-1}$ collapses $(\const_0,u)$ to $0$ and $(\const_1,u)$ to $1$ for every $u\in X_{\mathbf m'}$.
Together with~\lk{section*.46}{\textup{{\textup  {(i)}}\null }}, this gives the displayed bijection $\Sigma^\Delta(X)_{m_1,\mathbf m'}\cong\{0,1\}\amalg\coprod_{r=1}^{m_1}X_{\mathbf m'}$, natural in $X$ and $\mathbf m'$.
Under this bijection, for every $\theta_1\colon[a_1]\to[b_1]$ in $\Delta$, the map $\theta_1^*$ fixes $0,1$ and sends $(r,u)$ (with $1\leq r\leq b_1$ and $u\in X_{\mathbf m'}$) to $(t,u)$ if $\theta_1^*(\mathrm{st}_r)=\mathrm{st}_t$, to $1$ if $\theta_1^*(\mathrm{st}_r)=\const_1$, and to $0$ if $\theta_1^*(\mathrm{st}_r)=\const_0$.

Now let $B$ be a strict $(n-1)$-category; by \lk{notation.1.1.10}{Notation\nobreakspace 1.1.10\null }, $\ob(\Sigma(B))=\{0,1\}$, $\Hom_{\Sigma(B)}(0,1)=B$, $\Hom_{\Sigma(B)}(1,0)=\varnothing$, and $\Hom_{\Sigma(B)}(0,0)=\Hom_{\Sigma(B)}(1,1)=c_0$.
For $m_1=0$, $\nu(\Sigma(B))_{0,\mathbf m'}=\ob(\Sigma(B))=\{0,1\}$ agrees with $\Sigma^\Delta(\nu(B))_{0,\mathbf m'}$ (\lk{definition.1.1.15}{Definition\nobreakspace 1.1.15\null }).
For $m_1\geq1$, nonmonotone tuples $(x_0,\ldots,x_{m_1})\in\{0,1\}^{m_1+1}$ have empty summand in $\nu(\Sigma(B))_{m_1,\mathbf m'}$ because $\Hom_{\Sigma(B)}(1,0)=\varnothing$.
For monotone tuples $x\in\Delta^1_{m_1}$, since $\nu(c_0)_{\mathbf m'}=\ast$, the constant tuples $\const_0$ and $\const_1$ each contribute $\ast$, and each $\mathrm{st}_r$ ($1\leq r\leq m_1$) contributes $\nu(\Hom_{\Sigma(B)}(0,1))_{\mathbf m'}=\nu(B)_{\mathbf m'}$ from the factor $s=r$ and $\ast$ from the remaining factors.
This yields a levelwise bijection $\nu(\Sigma(B))_{m_1,\mathbf m'}\cong\Sigma^\Delta(\nu(B))_{m_1,\mathbf m'}$.
For every strict functor $h\colon B\to B'$, $\Sigma(h)$ fixes $\{0,1\}$ and acts on $\Hom_{\Sigma(B)}(0,1)=B$ by $h$, and simplicial operators in the last $n-1$ coordinates fix $\{0,1\}$ and act through $\nu(B)$.

Let $\theta_1\colon[a_1]\to[b_1]$ in $\Delta$.
Pulling back a constant tuple $\const_x$ ($x\in\{0,1\}$) along $\theta_1$ yields $\const_x$, so $\theta_1^*$ fixes $0,1\in\{0,1\}$.
Let $1\leq r\leq b_1$ and $u\in\nu(B)_{\mathbf m'}$, corresponding to $\mathrm{st}_r\in\Delta^1_{b_1}$, and set $y_i=\mathrm{st}_r(\theta_1(i))$ ($0\leq i\leq a_1$).
\begin{itemize}
  \item If $r\leq\theta_1(0)$, then $\theta_1(i)\geq r$ and hence $y_i=1$ for every $0\leq i\leq a_1$, so $\theta_1^*(r,u)=1$.
  \item If $r>\theta_1(a_1)$, then $\theta_1(i)<r$ and hence $y_i=0$ for every $0\leq i\leq a_1$, so $\theta_1^*(r,u)=0$.
  \item If $\theta_1(0)<r\leq\theta_1(a_1)$, then monotonicity of $\theta_1$ yields a unique $t\in\{1,\ldots,a_1\}$ with $\theta_1(t-1)<r\leq\theta_1(t)$.
  Then $y_i=0$ for $i<t$ and $y_i=1$ for $i\geq t$.
  The $t$-th morphism of $(y_0,\ldots,y_{a_1})$ is the composite of $u$ with identities of $\Hom_{\Sigma(B)}(0,0)$ and $\Hom_{\Sigma(B)}(1,1)$, which is $u$.
  Hence $\theta_1^*(r,u)=(t,u)$.
\end{itemize}
Comparing with \lk{equation.1.2}{Equation\nobreakspace 1.2\null } shows that the levelwise bijections assemble into an isomorphism $\nu(\Sigma(B))\cong\Sigma^\Delta(\nu(B))$ in $\sSet_n$, natural in $B$.
\end{proof}

\subsection{Globular sums and truncations}
\label{subsec:cells-globular-sums-truncations}

\begin{lemma}[Globular sums are compact]
\label{lem:cells-globular-sums-compact}
Let $n\geq0$.
The globes $c_0,\ldots,c_n$ are compact objects of $\Gaunt_n$ (\lk{definition.1.1.11}{Definition\nobreakspace 1.1.11\null }), and every finite colimit of compact objects of $\Gaunt_n$ is compact.
In particular, every object of $\Theta_n$ (\lk{notation.1.1.12}{Notation\nobreakspace 1.1.12\null }) is compact in $\Gaunt_n$.
\end{lemma}
\begin{proof}[prf:cells-globular-sums-compact]
A strict $n$-category $A$ is given by its sets of cells $\Hom(c_k,A)$ ($0\leq k\leq n$) and by operations and equations on finite limits of these sets (\lk{notation.1.1.10}{Notation\nobreakspace 1.1.10\null }).
Filtered colimits of sets commute with finite limits, so filtered colimits in $\StrCat_n$ are computed on the sets of cells.
Let $A=\colim_jA_j$ be such a colimit with every $A_j$ gaunt.
Every invertible $k$-cell of $A$, together with its inverse and the two equations between them, comes from some $A_j$, where the cell is an identity.
Hence $A$ is gaunt, and $\Hom(c_k,-)\colon\Gaunt_n\to\Set$ preserves filtered colimits for every $0\leq k\leq n$.
If $X=\colim_sX_s$ is a finite colimit of compact objects of $\Gaunt_n$, then $\Hom(X,-)\cong\lim_s\Hom(X_s,-)$ also preserves filtered colimits.
This proves the first assertion.

For $n\geq1$ and $m\geq0$, the object $([m];T_1,\ldots,T_m)$ of $\Theta_n$ (\lk{proposition.A.3.15}{Proposition\nobreakspace A.3.15\null }) is the iterated pushout
\[
  \Sigma(T_1)\mathop{\amalg}_{c_0}\cdots\mathop{\amalg}_{c_0}\Sigma(T_m),
\]
read as $c_0$ for $m=0$, by the embedding formula following \cite[{Definition~6.1}]{BSP21}.
Since $\Sigma$ preserves pushouts and $\Sigma(c_{k-1})=c_k$ for $1\leq k\leq n$, induction on $n$ shows that every object of $\Theta_n$ is an iterated pushout of globes.
\end{proof}

\begin{proposition}[Globular sums and simplices]
\label{prop:cells-globular-sums}
Let $n\geq0$.
\begin{enumerate}[label=\textup{(\roman*)}]
  \item\ilb{item:cells-basic-globular-sums-simplices}
    The functor from compact gaunt strict $n$-categories restricts to a fully faithful functor $\Theta_n\hookrightarrow\Catn{n}$ preserving the binary globular pushouts $c_k\amalg_{c_i}c_k$ ($0\leq i<k\leq n$).
  \item\ilb{item:cells-globular-sums-ordinals}
    For $n=1$ and $0\leq q\leq r$, the embedding $\Delta=\Theta_1\hookrightarrow\Catn{1}$ preserves the ordinal pushout
    \[
      \dg{16}{101.40756pt}{29.6262pt}{31.31499pt}
    \]
    In particular, $[m]\simeq[1]\amalg_{[0]}\cdots\amalg_{[0]}[1]$ for every $m\geq1$.
\end{enumerate}
\end{proposition}
\begin{proof}[prf:cells-globular-sums]
The objects of $\Theta_n$ are compact gaunt strict $n$-categories (\lk{lemma.1.1.20}{Lemma\nobreakspace 1.1.20\null }).
Hence full faithfulness of $\Theta_n\hookrightarrow\Catn{n}$ and preservation of $c_k\amalg_{c_i}c_k$ are given by \lk{section*.3078}{Theorem\nobreakspace A.3.8\null \nobreakspace\textup{{\textup  {(ii)}}\null }}.
For $n=1$ and $0\leq q\leq r$, the Segal condition (\lk{theorem.A.3.6}{Theorem\nobreakspace A.3.6\null }) gives natural equivalences
\[
  \Map([r],C)
  \simeq(N_1C)_r
  \simeq(N_1C)_q\mathop{\times}_{(N_1C)_0}(N_1C)_{r-q}
  \simeq\Map\bigl([q]\amalg_{[0]}[r-q],C\bigr)
\]
for every $C\in\Catn{1}$.
By Yoneda \cite[{Theorem~8.3.3.13, \href{https://kerodon.net/tag/03NJ}{Tag\nobreakspace 03NJ}}]{Lur18}, $[q]\amalg_{[0]}[r-q]\xrightarrow{\simeq}[r]$ in $\Catn{1}$.
Iterating gives $[m]\simeq[1]\amalg_{[0]}\cdots\amalg_{[0]}[1]$ for every $m\geq1$.
\end{proof}

\begin{definition}[Cells and composition]
\label{def:cells-composition}
Objects and morphisms of $\Theta_n$ and their images under $\Theta_n\hookrightarrow\Catn{n}$ (\lk{proposition.1.1.21}{Proposition\nobreakspace 1.1.21\null }) are denoted identically.
For $C\in\Catn{n}$ and $0\leq k\leq n$, a \emph{$k$-cell} of $C$ is a point $x\in\Map(c_k,C)$, with
\[
  x\sigma_i^\epsilon=x\circ\sigma_i^\epsilon\in\Map(c_i,C)\quad(i<k),
  \qquad
  1^{\ell}_x=x\circ\walkingid^{\ell}\in\Map(c_{k+\ell},C)\quad(k+\ell\leq n),
\]
and $1_x=1^{1}_x$.
For $0\leq i<k\leq n$, the space of \emph{composable pairs of $k$-cells in direction $i$} is $\Map(c_k,C)\times_{\Map(c_i,C)}\Map(c_k,C)$, formed along $(\sigma_i^+)^*$ and $(\sigma_i^-)^*$.
Its points are triples $(y,z,p)$ with $p$ a path $y\sigma_i^+\simeq z\sigma_i^-$; we omit $p$ when it is understood.
Under the identification with $\Map(c_k\amalg_{c_i}c_k,C)$ via $(\mathrm{in}_1,\mathrm{in}_2)$ (\lk{section*.50}{Proposition\nobreakspace 1.1.21\null \nobreakspace\textup{{\textup  {(i)}}\null }}), \emph{composition in direction $i$} is
\[
  \nabla_{i,k}^*\colon\Map(c_k,C)\mathop{\times}_{\Map(c_i,C)}\Map(c_k,C)\longrightarrow\Map(c_k,C),
  \qquad (y,z,p)\longmapsto z\circ_iy.
\]
A union of components $U\subseteq\Map(c_k,C)$ is \emph{closed under $\circ_i$} if $z\circ_iy\in U$ whenever $(y,z,p)$ is composable in direction $i$ with $y,z\in U$.
\end{definition}

\begin{lemma}[Units and compositions on nerves]
\label{lem:cells-nerve-operators}
Let $n\geq0$ and let $C\in\Catn{n}$.
For $0\leq i<k\leq n$, there is an equivalence
\[
  \Map(c_k\amalg_{c_i}c_k,C)\simeq(N_nC)_{1^i,2,1^{k-i-1},0^{n-k}},
\]
natural in $C$.
Under this equivalence and $\Map(c_j,C)\simeq(N_nC)_{1^j0^{n-j}}$ (\lk{theorem.A.3.6}{Theorem\nobreakspace A.3.6\null }), the following hold naturally in $C$:
\begin{equations*}[rL1l]
  \walkingid^* &\simeq s_0\colon(N_nC)_{1^{k-1},0,0^{n-k}}\longrightarrow(N_nC)_{1^{k-1},1,0^{n-k}} & \text{(coordinate $k$, $1\leq k\leq n$)},\\
  \nabla_{i,k}^* &\simeq d_1\colon(N_nC)_{1^i,2,1^{k-i-1},0^{n-k}}\longrightarrow(N_nC)_{1^i,1,1^{k-i-1},0^{n-k}} & \text{(coordinate $i+1$, $0\leq i<k\leq n$)}.
\end{equations*}
\end{lemma}
\begin{proof}[prf:cells-nerve-operators]
For $C\in\Catn{n}$ and $0\leq i<k\leq n$, applying the Segal condition in coordinate $i+1$ at $(1^i,\bullet,1^{k-i-1},0^{n-k})$ and reducedness at $m_{i+1}=0$ (\lk{theorem.A.3.6}{Theorem\nobreakspace A.3.6\null }) gives natural equivalences
\[
  (N_nC)_{1^i,2,1^{k-i-1},0^{n-k}}
  \simeq\Map(c_k,C)\mathop{\times}_{\Map(c_i,C)}\Map(c_k,C)
  \simeq\Map(c_k\amalg_{c_i}c_k,C)
\]
(\lk{section*.50}{Proposition\nobreakspace 1.1.21\null \nobreakspace\textup{{\textup  {(i)}}\null }}).
Since $N_n$ agrees with $\nu$ on compact gaunt strict $n$-categories (\lk{theorem.A.3.6}{Theorem\nobreakspace A.3.6\null }), evaluating the nerve operators on $c_{k-1}$ and on $c_k\amalg_{c_i}c_k$ gives by Yoneda \cite[{Theorem~8.3.3.13, \href{https://kerodon.net/tag/03NJ}{Tag\nobreakspace 03NJ}}]{Lur18} the identifications
\begin{equations*}[rL1l]
  s_0 &= \walkingid^* & \text{(coordinate $k$ at $(1^{k-1},\bullet,0^{n-k})$)},\\
  (d_2,d_1,d_0) &= (\mathrm{in}_1^*,\nabla_{i,k}^*,\mathrm{in}_2^*) & \text{(coordinate $i+1$ at $(1^i,\bullet,1^{k-i-1},0^{n-k})$)}.\qedhere
\end{equations*}
\end{proof}

\begin{proposition}[Truncation adjoints and nerves]
\label{prop:cells-truncations}
Let $n\geq0$ and let $0\leq k\leq n$.
Let $\pi\colon(\Delta^{\op})^n\to(\Delta^{\op})^k$ drop the last $n-k$ coordinates, and let $z\colon(\Delta^{\op})^k\to(\Delta^{\op})^n$ insert $0^{n-k}$.
\begin{enumerate}[label=\textup{(\roman*)}]
  \item\ilb{item:cells-basic-truncations}
    Under $N_n$ (\lk{convention.1.1.16}{Convention\nobreakspace 1.1.16\null }), constant extension $\pi^*$ and zero evaluation $z^*$ restrict to a fully faithful functor $\iota_{k,n}\colon\Catn{k}\hookrightarrow\Catn{n}$ and a right adjoint $(-)_{\leq k}\colon\Catn{n}\to\Catn{k}$, and $\iota_{k,n}$ admits a left adjoint $\tau_{\leq k}\colon\Catn{n}\to\Catn{k}$:
    \[
      \tau_{\leq k}\dashv\iota_{k,n}\dashv(-)_{\leq k}.
    \]
  \item\ilb{item:cells-truncations-globes}
    For $0\leq m\leq k\leq n$, we have $\iota_{k,n}\circ\iota_{m,k}\simeq\iota_{m,n}$, and the square
    \[
      \dg{17}{123.8872pt}{28.66841pt}{28.66841pt}
    \]
    commutes up to equivalence, where the vertical functors are the embeddings of \lk{proposition.1.1.21}{Proposition\nobreakspace 1.1.21\null }.
    Moreover, $\tau_{\leq k}(c_j)\simeq c_{\min(j,k)}$ for every $0\leq j\leq n$, and $\tau_{\leq k}(\walkingid)\colon\tau_{\leq k}(c_r)\to\tau_{\leq k}(c_{r-1})$ is an equivalence for every $k<r\leq n$.
\end{enumerate}
\end{proposition}

Loubaton constructs a left and a right adjoint to the inclusion of $(\infty,n)$-categories into $(\infty,\omega)$-categories \cite[{\S2.2.1}]{Lou24}.
They restrict to the adjoints above (\lk{lemma.1.3.14}{Lemma\nobreakspace 1.3.14\null }), which we compute here using the Segal nerve.
\begin{proof}[prf:cells-truncations]
\emph{Assertion~\lk{section*.54}{\textup{{\textup  {(i)}}\null }}.}
Since adjunctions compose, it suffices to treat $k=n-1$ with $n\geq1$.
Because $[0]$ is initial in $\Delta^{\op}$, we have $z\dashv\pi$ with $\pi z=\id$, so $\pi^*\dashv z^*$ has invertible unit $\id\xrightarrow{\simeq}z^*\pi^*$, and $\pi^*$ is fully faithful.
Constant simplicial spaces are complete Segal spaces.
Hence both $\pi^*$ and $z^*$ preserve reducedness, the Segal condition, and completeness (\lk{definition.1.1.13}{Definition\nobreakspace 1.1.13\null }), restricting to an adjunction $\iota_{n-1,n}\dashv(-)_{\leq n-1}$ with $\iota_{n-1,n}$ fully faithful.
As a left adjoint, $\iota_{n-1,n}$ preserves small colimits \cite[{Corollary~7.1.4.28, \href{https://kerodon.net/tag/02KE}{Tag\nobreakspace 02KE}}]{Lur18}; in particular, it is accessible.
Since $\Catn{m}\hookrightarrow\Fun((\Delta^{\op})^m,\Spa)$ is reflective (\lk{theorem.A.3.6}{Theorem\nobreakspace A.3.6\null }) and $\pi^*$ preserves small limits, $\iota_{n-1,n}$ preserves small limits.
By the adjoint functor theorem \cite[{Theorem~9.5.2.1, \href{https://kerodon.net/tag/06Q5}{Tag\nobreakspace 06Q5}}]{Lur18}, $\iota_{n-1,n}$ admits a left adjoint $\tau_{\leq n-1}$.
Composing these adjunctions along $\Catn{k}\hookrightarrow\Catn{k+1}\hookrightarrow\cdots\hookrightarrow\Catn{n}$ gives $\tau_{\leq k}\dashv\iota_{k,n}\dashv(-)_{\leq k}$.

\emph{Assertion~\lk{section*.55}{\textup{{\textup  {(ii)}}\null }}.}
Because $\iota_{k,n}$ is given on nerves by constant extension $\pi^*$ in the last $n-k$ coordinates, we have $\iota_{k,n}\circ\iota_{m,k}\simeq\iota_{m,n}$.
Since strict $n$-fold nerves of objects of $\Theta_k$ are constant in the last $n-k$ coordinates (\lk{definition.1.1.15}{Definition\nobreakspace 1.1.15\null }), the displayed square commutes up to equivalence.
For every $D\in\Catn{k}$ and every $0\leq j\leq n$, the natural equivalences
\[
  \Map_{\Catn{k}}(\tau_{\leq k}c_j,D)
  \simeq(N_n(\iota_{k,n} D))_{1^j0^{n-j}}
  \simeq(N_kD)_{1^{\min(j,k)}0^{k-\min(j,k)}}
  \simeq\Map_{\Catn{k}}(c_{\min(j,k)},D)
\]
yield $\tau_{\leq k}(c_j)\simeq c_{\min(j,k)}$ by Yoneda \cite[{Theorem~8.3.3.13, \href{https://kerodon.net/tag/03NJ}{Tag\nobreakspace 03NJ}}]{Lur18}.
Finally, for $D\in\Catn{k}$ and $k<r\leq n$, constancy of $N_n(\iota_{k,n}D)=\pi^*N_kD$ in coordinate $r>k$ makes $s_0$ in coordinate $r$ an equivalence.
By \lk{lemma.1.1.23}{Lemma\nobreakspace 1.1.23\null }, $\walkingid^*\colon\Map(c_{r-1},\iota_{k,n}D)\to\Map(c_r,\iota_{k,n}D)$ is an equivalence naturally in $D$.
By $\tau_{\leq k}\dashv\iota_{k,n}$ and Yoneda \cite[{Theorem~8.3.3.13, \href{https://kerodon.net/tag/03NJ}{Tag\nobreakspace 03NJ}}]{Lur18}, $\tau_{\leq k}(\walkingid)$ is an equivalence.
\end{proof}

\begin{notation}[Truncation functors]
\label{not:cells-truncations}
For $0\leq k\leq n$, the functors of \lk{proposition.1.1.24}{Proposition\nobreakspace 1.1.24\null } are denoted $\iota\colon\Catn{k}\hookrightarrow\Catn{n}$ (written $\iota_{k,n}$ when the dimensions need emphasis), $\tau_{\leq k}\colon\Catn{n}\to\Catn{k}$, and $(-)_{\leq k}\colon\Catn{n}\to\Catn{k}$.
\end{notation}

\begin{notation}[Globular boundaries]
\label{not:globular-boundaries}
For $k\geq0$, let $\Face_k=\{(i,\epsilon):0\leq i<k,\ \epsilon\in\{-,+\}\}$ ordered by $(i,\epsilon)<(j,\delta)\Leftrightarrow i<j$.
For $1\leq k\leq n+1$, write $\Face_k^\pm=\Face_{k-1}\cup\{(k-1,\pm)\}\subseteq\Face_k$.
For $0\leq k\leq n+1$, let $\Face_k\to\Theta_n$ be the functor $(i,\epsilon)\mapsto c_i$ sending $(i,\epsilon)<(j,\delta)$ to $\sigma_i^\epsilon\colon c_i\to c_j$; this is well defined by the strict globular identity $\sigma_j^\delta\sigma_i^\epsilon=\sigma_i^\epsilon\colon c_i\to c_r$ for $0\leq i<j<r\leq n$ and $\epsilon,\delta\in\{-,+\}$ (\lk{notation.1.1.10}{Notation\nobreakspace 1.1.10\null }).
The \emph{boundary of the $k$-globe} is the colimit in $\Catn{n}$
\[
  \partial c_k=\colim_{(i,\epsilon)\in\Face_k}c_i,
  \qquad \partial c_0=\varnothing.
\]
For $(i,\epsilon)\in\Face_k$, write $\sigma_i^\epsilon\colon c_i\to\partial c_k$ for the structure map of this colimit at $(i,\epsilon)$.
For $0\leq k\leq n$, the cocone $(\sigma_i^\epsilon\colon c_i\to c_k)$ induces the \emph{boundary inclusion} $\partial c_k\to c_k$.
A functor $\partial c_k\to C$ is a \emph{$(k-1)$-sphere} of $C$.
\end{notation}

\begin{lemma}[Nerves and pushouts of globe boundaries]
\label{lem:cells-boundary-nerve}
Let $n\geq0$.
\begin{enumerate}[label=\textup{(\roman*)}]
  \item\ilb{item:cells-boundary-nerve-pushout}
    For every $1\leq k\leq n+1$, the globular boundary $\partial c_k$ of \lk{notation.1.1.26}{Notation\nobreakspace 1.1.26\null } fits into a pushout square in $\Catn{n}$:
    \[
      \dg{18}{102.34366pt}{28.31004pt}{35.12892pt}
    \]
  \item\ilb{item:cells-boundary-nerve-strict}
    For every $0\leq k\leq n+1$, write $\partial c_k^{\mathrm{str}}$ for the strict $n$-category $\varnothing$ if $k=0$ and $\Sigma^{k-1}(\{0,1\})$ if $1\leq k\leq n+1$.
    Then $\partial c_k^{\mathrm{str}}$ is compact gaunt and $N_n\partial c_k\simeq\nu(\partial c_k^{\mathrm{str}})$, where $\partial c_k$ is the colimit of \lk{notation.1.1.26}{Notation\nobreakspace 1.1.26\null }.
    For $1\leq k\leq n+1$, $N_n\partial c_k\simeq N_nc_{k-1}\amalg_{N_n\partial c_{k-1}}N_nc_{k-1}$ pointwise in $\Fun((\Delta^{\op})^n,\Spa)$.
    For $0\leq k\leq n$, the map $N_n\partial c_k\to N_nc_k$ is a degreewise injection of set-valued functors.
\end{enumerate}
\end{lemma}
\begin{proof}[prf:cells-boundary-nerve]
\emph{Assertion~\lk{section*.57}{\textup{{\textup  {(i)}}\null }}.}
For $1\leq k\leq n+1$, the subposets $\Face_k^\pm=\Face_{k-1}\cup\{(k-1,\pm)\}\subseteq\Face_k$ cover every chain of $\Face_k$ with intersection $\Face_{k-1}$ and have maxima $(k-1,\pm)$.
Hence their colimits are $c_{k-1}$ by \lk{section*.3052}{Proposition\nobreakspace A.1.3\null \nobreakspace\textup{{\textup  {(i)}}\null }} and \cite[{dual of Corollary~7.2.2.3, \href{https://kerodon.net/tag/02XR}{Tag\nobreakspace 02XR}}]{Lur18}.
Applying \lk{proposition.A.1.7}{Proposition\nobreakspace A.1.7\null } yields the displayed pushout square in $\Catn{n}$.

\emph{Assertion~\lk{section*.58}{\textup{{\textup  {(ii)}}\null }}.}
For $n\geq1$, the strict suspension $\Sigma$ of \lk{notation.1.1.10}{Notation\nobreakspace 1.1.10\null } agrees on $\Theta_{n-1}$ with the wreath suspension $\Sigma$ of \lk{notation.1.1.12}{Notation\nobreakspace 1.1.12\null } by the embedding formula following \cite[{Definition~6.1}]{BSP21}.
In strict $n$-categories, define $\partial c_0^{\mathrm{str}}=\varnothing$, $c_k=\Sigma^k(c_0)$ for $0\leq k\leq n$, and
\[
  \partial c_k^{\mathrm{str}}=\Sigma^{k-1}(\{0,1\})\cong c_{k-1}\amalg_{\partial c_{k-1}^{\mathrm{str}}}c_{k-1}
  \qquad(1\leq k\leq n+1),
\]
where $\{0,1\}$ is regarded as a discrete strict $(n-k+1)$-category; for $1\leq k\leq n$, $\Sigma(\varnothing)=\{0,1\}$ so $\partial c_k^{\mathrm{str}}=\Sigma^k(\varnothing)$, and $\partial c_k^{\mathrm{str}}\to c_k$ equals $\Sigma^k(\varnothing\to c_0)$ for $0\leq k\leq n$.
Each $\partial c_k^{\mathrm{str}}$ ($0\leq k\leq n+1$) is gaunt, and it is compact by induction on $k$ along the displayed pushouts (\lk{lemma.1.1.20}{Lemma\nobreakspace 1.1.20\null }).
Hence $N_n\partial c_k^{\mathrm{str}}\simeq\nu(\partial c_k^{\mathrm{str}})$ by \lk{theorem.A.3.6}{Theorem\nobreakspace A.3.6\null } and \lk{section*.3077}{Theorem\nobreakspace A.3.8\null \nobreakspace\textup{{\textup  {(i)}}\null }}, with $\nu(\varnothing)=\varnothing$ initial.

By \lk{lemma.1.1.19}{Lemma\nobreakspace 1.1.19\null } applied $k$ times to the injection $\nu(\varnothing)=\varnothing\hookrightarrow\ast=\nu(c_0)$ in dimension $n-k$, the map $\nu(\partial c_k^{\mathrm{str}})\to\nu(c_k)$ is degreewise injective for every $0\leq k\leq n$.
We next show by induction on $k\geq1$, simultaneously for all ambient dimensions $n\geq k-1$, that in $\sSet_n$ we have $\nu(\partial c_k^{\mathrm{str}})\cong\nu(c_{k-1})\amalg_{\nu(\partial c_{k-1}^{\mathrm{str}})}\nu(c_{k-1})$ degreewise in $\Set$.
For $k=1$ and every $n\geq0$, $\nu(\partial c_1^{\mathrm{str}})=\{0,1\}=\nu(c_0)\amalg_\varnothing\nu(c_0)$ degreewise.
For $k\geq2$ and $n\geq k-1$, the summand formula of \lk{section*.47}{Lemma\nobreakspace 1.1.19\null \nobreakspace\textup{{\textup  {(ii)}}\null }} shows that $\Sigma^\Delta\colon\sSet_{n-1}\to\sSet_n$ preserves degreewise pushouts in $\Set$, because coproducts commute with pushouts in $\Set$ and $\{0,1\}\amalg_{\{0,1\}}\{0,1\}\cong\{0,1\}$.
Applying $\Sigma^\Delta$ to the inductive pushout for $k-1$ in ambient dimension $n-1$ yields the degreewise pushout for $k$ in ambient dimension $n$.

For every $1\leq k\leq n+1$, the map $\nu(\partial c_{k-1}^{\mathrm{str}})\to\nu(c_{k-1})$ is degreewise injective because $k-1\leq n$.
By \lk{lemma.1.1.6}{Lemma\nobreakspace 1.1.6\null } applied degreewise, the square of strict nerves with corners $\nu(\partial c_{k-1}^{\mathrm{str}})$, $\nu(c_{k-1})$, $\nu(c_{k-1})$, and $\nu(\partial c_k^{\mathrm{str}})$ is a pushout in $\Fun((\Delta^{\op})^n,\Spa)$, and hence in the reflective subcategory $\Catn{n}$ (\lk{theorem.A.3.6}{Theorem\nobreakspace A.3.6\null }).
Induction on $0\leq k\leq n+1$ using~\lk{section*.57}{\textup{{\textup  {(i)}}\null }} therefore identifies the colimit $\partial c_k$ of \lk{notation.1.1.26}{Notation\nobreakspace 1.1.26\null } with $\partial c_k^{\mathrm{str}}$ in $\Catn{n}$, yielding $N_n\partial c_k\simeq\nu(\partial c_k^{\mathrm{str}})$ and all assertions of~\lk{section*.58}{\textup{{\textup  {(ii)}}\null }}.
\end{proof}

\begin{proposition}[Basic properties of cells and globes]
\label{prop:cells-basic}
Let $n\geq0$.
\begin{enumerate}[label=\textup{(\roman*)}]
  \item\ilb{item:cells-basic-identities}
    For every $C\in\Catn{n}$ and every $1\leq k\leq n$, $\walkingid^*\colon\Map(c_{k-1},C)\to\Map(c_k,C)$ is a monomorphism.
  \item\ilb{item:cells-basic-spaces}
    For every $0\leq k\leq n$ and every $X\in\Spa=\Catn{0}$ viewed in $\Catn{n}$ via \lk{notation.1.1.25}{Notation\nobreakspace 1.1.25\null }, $\Map(c_0,X)\simeq X$ and $(\walkingid^{k})^*\colon\Map(c_0,X)\to\Map(c_k,X)$ is an equivalence.
  \item\ilb{item:cells-basic-globular-identities}
    For all signs $\epsilon,\delta\in\{-,+\}$, the following identities hold in $\Theta_n$, and hence in $\Catn{n}$:
    \begin{enumerate}[label=\textup{(\alph*)}]
      \item\ilb{item:cells-basic-composition-globular-face-inclusions}
        $\sigma_j^\delta\sigma_i^\epsilon=\sigma_i^\epsilon\colon c_i\to c_k$ for $0\leq i<j<k\leq n$;
      \item\ilb{item:cells-basic-identity-collapse-globular-faces}
        $\walkingid\,\sigma_{k-1}^\epsilon=\id_{c_{k-1}}$ for $1\leq k\leq n$, and $\walkingid\,\sigma_i^\epsilon=\sigma_i^\epsilon\colon c_i\to c_{k-1}$ for $0\leq i<k-1<n$;
      \item\ilb{item:cells-basic-codiagonals-globular-faces}
        $\nabla_{i,k}\,\sigma_j^\epsilon=(\sigma_j^\epsilon\amalg_{c_i}\sigma_j^\epsilon)\,\nabla_{i,j}$ for $0\leq i<j<k\leq n$, and $\nabla_{i,k}\,\sigma_i^-=\mathrm{in}_1\sigma_i^-$, $\nabla_{i,k}\,\sigma_i^+=\mathrm{in}_2\sigma_i^+$;
      \item\ilb{item:cells-basic-retractions-globular-codiagonals}
        $r_{i,k}^+\nabla_{i,k}=\id_{c_k}=r_{i,k}^-\nabla_{i,k}$ for $0\leq i<k\leq n$;
      \item\ilb{item:cells-basic-identity-collapse-globular-codiagonals}
        $(\walkingid\amalg_{c_i}\walkingid)\,\nabla_{i,k}=\nabla_{i,k-1}\,\walkingid$ for $0\leq i<k-1<n$;
      \item\ilb{item:cells-basic-iterated-identity-codiagonals}
        $(\walkingid^{\ell}\amalg_{c_i}\walkingid^{\ell})\,\nabla_{i,k}=\nabla_{i,k-\ell}\,\walkingid^{\ell}$ for $0\leq i<k\leq n$ and $0\leq\ell<k-i$.
    \end{enumerate}
\end{enumerate}
\end{proposition}
\begin{proof}[prf:cells-basic]
\emph{Assertion~\lk{section*.60}{\textup{{\textup  {(i)}}\null }}.}
By \lk{lemma.1.1.23}{Lemma\nobreakspace 1.1.23\null }, $\walkingid^*\colon\Map(c_{k-1},C)\to\Map(c_k,C)$ is $s_0\colon W_0\to W_1$ for the complete Segal space $W_\bullet=(N_nC)_{1^{k-1},\bullet,0^{n-k}}$ (\lk{definition.1.1.13}{Definition\nobreakspace 1.1.13\null }, \lk{convention.1.1.16}{Convention\nobreakspace 1.1.16\null }).
By \lk{proposition.A.3.9}{Proposition\nobreakspace A.3.9\null } and \lk{lemma.1.1.5}{Lemma\nobreakspace 1.1.5\null }, $s_0$ is an equivalence onto a union of components of $W_1$, hence a monomorphism.

\emph{Assertion~\lk{section*.61}{\textup{{\textup  {(ii)}}\null }}.}
By \lk{section*.54}{Proposition\nobreakspace 1.1.24\null \nobreakspace\textup{{\textup  {(i)}}\null }}, $N_n(\iota_{0,n}X)$ is constant at $X$.
Hence $\Map(c_0,X)\simeq X$, and by \lk{lemma.1.1.23}{Lemma\nobreakspace 1.1.23\null }, $(\walkingid^k)^*$ is equivalent to $\id_X$.

\emph{Assertion~\lk{section*.62}{\textup{{\textup  {(iii)}}\null }}.}
Identities~\lk{section*.63}{\textup{{\textup  {(iii)}}\null }\nobreakspace \textup{{\textup  {(a)}}\null }}--\lk{section*.67}{\textup{{\textup  {(iii)}}\null }\nobreakspace \textup{{\textup  {(e)}}\null }} hold in strict $n$-categories, and iterating~\lk{section*.67}{\textup{{\textup  {(iii)}}\null }\nobreakspace \textup{{\textup  {(e)}}\null }} yields~\lk{section*.68}{\textup{{\textup  {(iii)}}\null }\nobreakspace \textup{{\textup  {(f)}}\null }}.
Passing along $\Theta_n\hookrightarrow\Catn{n}$ (\lk{section*.50}{Proposition\nobreakspace 1.1.21\null \nobreakspace\textup{{\textup  {(i)}}\null }}) transports them to $\Catn{n}$.
\end{proof}

\begin{lemma}[Lower-dimensional objects]
\label{lem:cells-lower-objects}
Let $0\leq k\leq n$ and let $\iota\colon\Catn{k}\hookrightarrow\Catn{n}$ be the functor of \lk{notation.1.1.25}{Notation\nobreakspace 1.1.25\null }.
\begin{enumerate}[label=\textup{(\roman*)}]
  \item\ilb{item:cells-lower-objects-dimensional-inclusion-preserves-limits-colimits}
    The functor $\iota$ preserves small limits and small colimits.
  \item\ilb{item:cells-lower-objects-dimensional-inclusion-preserves-globular-structure}
    We have $\iota(c_j)\simeq c_j$ for $0\leq j\leq k$, $\iota(c_j\amalg_{c_i}c_j)\simeq c_j\amalg_{c_i}c_j$ for $0\leq i<j\leq k$, and $\iota(\partial c_j)\simeq\partial c_j$ for $0\leq j\leq k+1$; under these equivalences, $\iota$ sends $\sigma_i^\epsilon$, $\walkingid$, $\nabla_{i,j}$, $r_{i,j}^\pm$, and the boundary inclusions to the maps of the same names.
  \item\ilb{item:cells-lower-objects-mapping-spaces-truncation-counit}
    For $A\in\Catn{k}$ and $C\in\Catn{n}$, composition with the counit $\iota(C_{\leq k})\to C$ is an equivalence $\Map(\iota A,\iota(C_{\leq k}))\xrightarrow{\simeq}\Map(\iota A,C)$, and the unit $A\to(\iota A)_{\leq k}$ is an equivalence.
  \item\ilb{item:cells-lower-objects-truncation-counit-monomorphism}
    The counit $\iota(C_{\leq k})\to C$ is a monomorphism in $\Catn{n}$.
  \item\ilb{item:cells-lower-objects-terminal}
    The $0$-globe $c_0\simeq\iota_{0,n}(\ast)$ is terminal in $\Catn{n}$.
\end{enumerate}
\end{lemma}
\begin{proof}[prf:cells-lower-objects]
\emph{Assertion~\lk{section*.70}{\textup{{\textup  {(i)}}\null }}.}
The functor $\iota$ is both a left and a right adjoint (\lk{section*.54}{Proposition\nobreakspace 1.1.24\null \nobreakspace\textup{{\textup  {(i)}}\null }}), hence preserves small limits and small colimits \cite[{Corollary~7.1.4.28, \href{https://kerodon.net/tag/02KE}{Tag\nobreakspace 02KE}}]{Lur18}.

\emph{Assertion~\lk{section*.71}{\textup{{\textup  {(ii)}}\null }}.}
Compatibility with $\Theta_k\hookrightarrow\Theta_n$ (\lk{section*.55}{Proposition\nobreakspace 1.1.24\null \nobreakspace\textup{{\textup  {(ii)}}\null }}) gives the equivalences on globular sums and their structure maps, and preservation of small colimits (\lk{section*.70}{\textup{{\textup  {(i)}}\null }}) gives the equivalences on the boundary colimits $\partial c_j$ of \lk{notation.1.1.26}{Notation\nobreakspace 1.1.26\null }.

\emph{Assertion~\lk{section*.72}{\textup{{\textup  {(iii)}}\null }}.}
Full faithfulness of $\iota$ (\lk{section*.54}{Proposition\nobreakspace 1.1.24\null \nobreakspace\textup{{\textup  {(i)}}\null }}) makes the first factor of the adjunction equivalence $\Map(A,C_{\leq k})\to\Map(\iota A,\iota(C_{\leq k}))\to\Map(\iota A,C)$ an equivalence, hence also the second.
Likewise, $\Map(A',A)\to\Map(A',(\iota A)_{\leq k})\simeq\Map(\iota A',\iota A)$ is an equivalence for every $A'\in\Catn{k}$, so the unit $A\to(\iota A)_{\leq k}$ is an equivalence by Yoneda \cite[{Theorem~8.3.3.13, \href{https://kerodon.net/tag/03NJ}{Tag\nobreakspace 03NJ}}]{Lur18}.

\emph{Assertion~\lk{section*.73}{\textup{{\textup  {(iv)}}\null }}.}
By \cite[{Corollary~7.6.2.27, \href{https://kerodon.net/tag/05FT}{Tag\nobreakspace 05FT}}]{Lur18}, the counit $\iota(C_{\leq k})\to C$ is a monomorphism if and only if its diagonal is an equivalence.
Since $\Map(c_r,-)$ preserves pullbacks, by \lk{section*.3079}{Theorem\nobreakspace A.3.8\null \nobreakspace\textup{{\textup  {(iii)}}\null }} it suffices to show that $\Map(c_r,-)$ sends the counit to a monomorphism of spaces for every $0\leq r\leq n$.
For $r\leq k$, it induces an equivalence by~\lk{section*.72}{\textup{{\textup  {(iii)}}\null }}.
For $r>k$, consider the naturality square for $\walkingid^{r-k}\colon c_r\to c_k$:
\[
  \dg{19}{177.6027pt}{28.31947pt}{28.31947pt}
\]
The top map is an equivalence by~\lk{section*.72}{\textup{{\textup  {(iii)}}\null }}, and the left map is an equivalence by \lk{section*.55}{Proposition\nobreakspace 1.1.24\null \nobreakspace\textup{{\textup  {(ii)}}\null }} and $\tau_{\leq k}\dashv\iota$.
Hence the bottom map is equivalent to the right map, which is a composite of monomorphisms of spaces by \lk{section*.60}{Proposition\nobreakspace 1.1.28\null \nobreakspace\textup{{\textup  {(i)}}\null }} and therefore a monomorphism.

\emph{Assertion~\lk{section*.74}{\textup{{\textup  {(v)}}\null }}.}
Since $\ast$ is terminal in $\Catn{0}=\Spa$ and $\iota_{0,n}\colon\Catn{0}\hookrightarrow\Catn{n}$ preserves small limits by~\lk{section*.70}{\textup{{\textup  {(i)}}\null }}, $c_0\simeq\iota_{0,n}(\ast)$ is terminal in $\Catn{n}$.
\end{proof}

\begin{convention}[Suppressing dimension inclusions]
\label{conv:cells-inclusions-groupoid}
From now on, $\iota$ (\lk{lemma.1.1.29}{Lemma\nobreakspace 1.1.29\null }) is omitted from the notation: for $0\leq k\leq n$, $\Catn{k}\hookrightarrow\Catn{n}$ is treated as a full subcategory closed under small limits and colimits and containing $c_j$ for $j\leq k$, $c_j\amalg_{c_i}c_j$ for $i<j\leq k$, and $\partial c_j$ for $j\leq k+1$.
\end{convention}

\begin{notation}[Groupoid completion]
\label{not:cells-groupoid-completion}
Write $\abs{-}=\tau_{\leq0}\colon\Catn{n}\to\Spa$ for \emph{groupoid completion}, the left adjoint to $\Spa=\Catn{0}\hookrightarrow\Catn{n}$ (\lk{notation.1.1.25}{Notation\nobreakspace 1.1.25\null }), and write $\eta_X\colon X\to\abs{X}$ for its unit at $X\in\Catn{n}$.
\end{notation}

\begin{lemma}[Cells above the dimension are iterated identities]
\label{lem:cells-truncation-globes}
Let $0\leq k\leq i\leq j\leq n$ and let $C\in\Catn{k}$.
Then
\[
  (\walkingid^{j-i})^*\colon\Map(c_i,C)\longrightarrow\Map(c_j,C)
\]
is an equivalence, and if $i<j$ its inverse is $(\sigma_i^\epsilon)^*$ for either sign $\epsilon\in\{-,+\}$.
\end{lemma}
\begin{proof}[prf:cells-truncation-globes]
By \lk{section*.55}{Proposition\nobreakspace 1.1.24\null \nobreakspace\textup{{\textup  {(ii)}}\null }}, $\tau_{\leq k}(\walkingid)\colon\tau_{\leq k}(c_r)\to\tau_{\leq k}(c_{r-1})$ is an equivalence for every $i<r\leq j$, so their composite $\tau_{\leq k}(\walkingid^{j-i})$ is an equivalence (trivially for $i=j$).
Under $\tau_{\leq k}\dashv\iota$ (\lk{section*.54}{Proposition\nobreakspace 1.1.24\null \nobreakspace\textup{{\textup  {(i)}}\null }}), $(\walkingid^{j-i})^*$ identifies with the equivalence $\Map_{\Catn{k}}(\tau_{\leq k}c_i,C)\xrightarrow{\simeq}\Map_{\Catn{k}}(\tau_{\leq k}c_j,C)$.
If $i<j$, then $\walkingid^{j-i}\sigma_i^\epsilon=\id_{c_i}$ by \lk{section*.64}{Proposition\nobreakspace 1.1.28\null \nobreakspace\textup{{\textup  {(iii)}}\null }\nobreakspace\textup{{\textup  {(b)}}\null }}, so $(\sigma_i^\epsilon)^*$ is a left inverse, and hence the inverse, of $(\walkingid^{j-i})^*$.
\end{proof}

\begin{lemma}[Identity cells are units for composition]
\label{lem:cells-unit-decompositions}
Let $C\in\Catn{n}$, let $0\leq i<k\leq n$, and let $(y,z,p)$ be a composable pair of $k$-cells of $C$ in direction $i$ (\lk{definition.1.1.22}{Definition\nobreakspace 1.1.22\null }).
\begin{enumerate}[label=\textup{(\roman*)}]
  \item\ilb{item:cells-unit-decompositions-left-composition-identity-cell}
    If $z\in\im\bigl((\walkingid^{k-i})^*\bigr)$, then $z\circ_iy\simeq y$.
  \item\ilb{item:cells-unit-decompositions-right-composition-identity-cell}
    If $y\in\im\bigl((\walkingid^{k-i})^*\bigr)$, then $z\circ_iy\simeq z$.
\end{enumerate}
\end{lemma}
\begin{proof}[prf:cells-unit-decompositions]
We prove~\lk{section*.77}{\textup{{\textup  {(i)}}\null }}; the proof of~\lk{section*.78}{\textup{{\textup  {(ii)}}\null }} follows by exchanging $\mathrm{in}_1$ with $\mathrm{in}_2$, $\sigma_i^-$ with $\sigma_i^+$, and $r_{i,k}^+$ with $r_{i,k}^-$.
Consider the commutative diagram in $\Catn{n}$
\[
  \dg{20}{159.59908pt}{32.02798pt}{29.76254pt}
\]
The left square is a pushout (\lk{section*.50}{Proposition\nobreakspace 1.1.21\null \nobreakspace\textup{{\textup  {(i)}}\null }}), and the outer rectangle has horizontal composites $\walkingid^{k-i}\sigma_i^-=\id_{c_i}$ (\lk{section*.64}{Proposition\nobreakspace 1.1.28\null \nobreakspace\textup{{\textup  {(iii)}}\null }\nobreakspace\textup{{\textup  {(b)}}\null }}) and $r_{i,k}^+\mathrm{in}_1=\id_{c_k}$ (\lk{notation.1.1.10}{Notation\nobreakspace 1.1.10\null }), hence is also a pushout.
By pushout cancellation \cite[{Proposition~7.6.2.40, \href{https://kerodon.net/tag/03FZ}{Tag\nobreakspace 03FZ}}]{Lur18}, the right square is a pushout in $\Catn{n}$, so applying $\Map(-,C)$ exhibits $\Map(c_k,C)$ via $(r_{i,k}^+)^*$ as the pullback of $\mathrm{in}_2^*\colon\Map(c_k\amalg_{c_i}c_k,C)\to\Map(c_k,C)$ along $(\walkingid^{k-i})^*$.
Thus every composable pair $(y,z,p)$ with $z\in\im((\walkingid^{k-i})^*)$ lifts to some $y'\in\Map(c_k,C)$ with $(y,z,p)\simeq(r_{i,k}^+)^*y'$.
Applying $\mathrm{in}_1^*$ gives $y\simeq(r_{i,k}^+\mathrm{in}_1)^*y'=y'$, and applying $\nabla_{i,k}^*$ gives $z\circ_iy\simeq(r_{i,k}^+\nabla_{i,k})^*y'=y'\simeq y$ by \lk{section*.66}{Proposition\nobreakspace 1.1.28\null \nobreakspace\textup{{\textup  {(iii)}}\null }\nobreakspace\textup{{\textup  {(d)}}\null }}.
\end{proof}

\section{The factorization system}\label{sec:cells-factorization}

\begin{definition}[Orthogonality, factorization systems, and saturated classes]
\label{def:cells-orthogonality}
Let $\cC$ be an $\infty$-category and let $S$ be a collection of morphisms of $\cC$.
Write $a\perp b$ when a morphism $a$ is \emph{left orthogonal} to $b$ (and $b$ is \emph{right orthogonal} to $a$) in the sense of \cite[{Definition~9.6.6.1, \href{https://kerodon.net/tag/04NN}{Tag\nobreakspace 04NN}}]{Lur18}, and write ${}^\perp S$ and $S^\perp$ for the collections of morphisms left and right orthogonal to $S$.
A \emph{factorization system} on $\cC$ is a pair $(S_L,S_R)$ of collections of morphisms in the sense of \cite[{Definition~9.6.8.1, \href{https://kerodon.net/tag/04PD}{Tag\nobreakspace 04PD}}]{Lur18}.
If $\cC$ is presentable, a class of morphisms of $\cC$ is \emph{saturated} if it contains all equivalences and is closed under composition, cobase change, and small colimits in $\Fun([1],\cC)$ (\cite[{Definition~9.6.9.2, \href{https://kerodon.net/tag/06X4}{Tag\nobreakspace 06X4}}]{Lur18}, \cite[{Remark~9.6.9.7, \href{https://kerodon.net/tag/06X9}{Tag\nobreakspace 06X9}}]{Lur18}).
\end{definition}

\begin{proposition}[Orthogonal classes]
\label{src:cells-htt-orthogonal-classes}
Let $\cC$ be an $\infty$-category and let $S$ be a collection of morphisms of $\cC$ (\lk{definition.1.2.1}{Definition\nobreakspace 1.2.1\null }).
The classes $S^\perp$ and ${}^\perp S$ contain all equivalences (\cite[{Remark~9.6.6.9, \href{https://kerodon.net/tag/06WA}{Tag\nobreakspace 06WA}}]{Lur18}) and are closed under retracts (\cite[{Corollary~9.6.6.13, \href{https://kerodon.net/tag/04P3}{Tag\nobreakspace 04P3}}]{Lur18}) and composition (\cite[{Proposition~9.6.6.10, \href{https://kerodon.net/tag/06WB}{Tag\nobreakspace 06WB}}]{Lur18}).
If $g\in S^\perp$, then $f\in S^\perp$ if and only if $gf\in S^\perp$; if $f\in{}^\perp S$, then $g\in{}^\perp S$ if and only if $gf\in{}^\perp S$ (\cite[{Remark~9.6.6.3, \href{https://kerodon.net/tag/04NQ}{Tag\nobreakspace 04NQ}}]{Lur18}, \cite[{Proposition~9.6.6.10, \href{https://kerodon.net/tag/06WB}{Tag\nobreakspace 06WB}}]{Lur18}).
The class $S^\perp$ is closed under base change and under $K$-indexed limits in $\Fun([1],\cC)$ whenever $\cC$ admits $K$-indexed limits; dually (\cite[{Remark~9.6.6.3, \href{https://kerodon.net/tag/04NQ}{Tag\nobreakspace 04NQ}}]{Lur18}), ${}^\perp S$ is closed under cobase change (\cite[{Corollary~9.6.6.14, \href{https://kerodon.net/tag/04P4}{Tag\nobreakspace 04P4}}]{Lur18}) and under $K$-indexed colimits in $\Fun([1],\cC)$ whenever $\cC$ admits $K$-indexed colimits (\cite[{Proposition~9.6.6.12, \href{https://kerodon.net/tag/06WC}{Tag\nobreakspace 06WC}}]{Lur18}).
\end{proposition}

\begin{proposition}[{Orthogonality across adjunctions \cite[{Remark~5.2.8.7}]{Lur09}}]
\label{src:cells-htt-adjoint-orthogonality}
For an adjunction $F\dashv G$ between $\infty$-categories, a morphism $f$ of the source of $F$ and a morphism $g$ of the source of $G$ satisfy $f\perp G(g)$ if and only if $F(f)\perp g$ (\lk{definition.1.2.1}{Definition\nobreakspace 1.2.1\null }).
\end{proposition}

\begin{proposition}[{Factorization classes are orthogonals \cite[{Proposition~9.6.8.13, \href{https://kerodon.net/tag/04PJ}{Tag\nobreakspace 04PJ}}]{Lur18} and \cite[{Remark~9.6.8.2, \href{https://kerodon.net/tag/04PE}{Tag\nobreakspace 04PE}}]{Lur18}}]
\label{src:cells-htt-factorization-orthogonals}
If $(S_L,S_R)$ is a factorization system on an $\infty$-category $\cC$ (\lk{definition.1.2.1}{Definition\nobreakspace 1.2.1\null }), then $S_L={}^\perp S_R$ and $S_R=S_L^\perp$.
\end{proposition}

\begin{proposition}[{Factorizations form a trivial fibration \cite[{Proposition~9.6.8.8, \href{https://kerodon.net/tag/04QD}{Tag\nobreakspace 04QD}}]{Lur18}}]
\label{src:cells-htt-factorization-fibration}
Let $(S_L,S_R)$ be a factorization system on an $\infty$-category $\cC$ (\lk{definition.1.2.1}{Definition\nobreakspace 1.2.1\null }) whose classes are stable under equivalence in $\Fun([1],\cC)$ and contain every equivalence.
Let $\Fun'([2],\cC)\hookrightarrow\Fun([2],\cC)$ be the full subcategory of composable pairs $(a,m)$ with $a\in S_L$ and $m\in S_R$.
Then restriction along $d^1\colon[1]\to[2]$ ($0\mapsto0$, $1\mapsto2$) is a trivial Kan fibration $\Fun'([2],\cC)\xrightarrow{\simeq}\Fun([1],\cC)$.
\end{proposition}

\begin{proposition}[{Left orthogonals are saturated \cite[{Example~9.6.9.3, \href{https://kerodon.net/tag/06X5}{Tag\nobreakspace 06X5}}]{Lur18}}]
\label{src:cells-htt-saturated-orthogonals}
If $\cC$ is a presentable $\infty$-category, then ${}^\perp S$ is saturated (\lk{definition.1.2.1}{Definition\nobreakspace 1.2.1\null }) for every collection $S$ of morphisms of $\cC$.
\end{proposition}

\begin{proposition}[{Saturated classes of small generation \cite[{Theorem~9.6.9.8, \href{https://kerodon.net/tag/04PN}{Tag\nobreakspace 04PN}}]{Lur18} and \cite[{Remark~9.6.9.6, \href{https://kerodon.net/tag/06X8}{Tag\nobreakspace 06X8}}]{Lur18}}]
\label{src:cells-htt-small-generation}
Let $\cC$ be a presentable $\infty$-category, let $S$ be a small set of morphisms of $\cC$, and let $\overline S$ be the smallest saturated class containing $S$ (\lk{definition.1.2.1}{Definition\nobreakspace 1.2.1\null }).
Then $(\overline S,\overline S^\perp)$ is a factorization system on $\cC$.
\end{proposition}

\begin{proposition}[{The right class is reflective \cite[{Lemma~5.2.8.19}]{Lur09}}]
\label{src:cells-htt-right-class-reflective}
For a factorization system $(S_L,S_R)$ on an $\infty$-category $\cC$ (\lk{definition.1.2.1}{Definition\nobreakspace 1.2.1\null }), the full subcategory of $\Fun([1],\cC)$ spanned by $S_R$ is reflective, and a morphism $h\to g$ of $\Fun([1],\cC)$ with $g\in S_R$ is a reflection unit exactly when its source component lies in $S_L$ and its target component is an equivalence.
\end{proposition}

\begin{corollary}[The left class is coreflective]
\label{cor:cells-left-class-coreflective}
For a factorization system $(S_L,S_R)$ on an $\infty$-category $\cC$, the full subcategory of $\Fun([1],\cC)$ spanned by $S_L$ is coreflective with counits having source component an equivalence and target component in $S_R$.
\end{corollary}
\begin{proof}[prf:cells-left-class-coreflective]
The axioms of \lk{definition.1.2.1}{Definition\nobreakspace 1.2.1\null } are self-dual, so $(S_R,S_L)$ is a factorization system on $\cC^{\op}$; apply \lk{proposition.1.2.8}{Proposition\nobreakspace 1.2.8\null } to it.
\end{proof}

\begin{lemma}[Orthogonality and mapping spaces]
\label{lem:cells-orthogonality}
Let $a\colon A\to P$ and $b\colon B\to Q$ be morphisms of an $\infty$-category $\cC$, and consider the naturality square of mapping spaces
\begin{equation}\label{eq:cells-orthogonality}
  \dg{21}{151.78091pt}{30.08571pt}{30.08574pt}
\end{equation}
The square \lk{equation.1.3}{Equation\nobreakspace 1.3\null } is cartesian if and only if $a\perp b$ (\lk{definition.1.2.1}{Definition\nobreakspace 1.2.1\null }).
In this case, for every $u\colon A\to B$, postcomposition with $b$ is an equivalence
\[
  \Map_{\cC_{A/}}\bigl((P,a),(B,u)\bigr)\xrightarrow{\ \simeq\ }\Map_{\cC_{A/}}\bigl((P,a),(Q,bu)\bigr).
\]
\end{lemma}
\begin{proof}[prf:cells-orthogonality]
\lk{equation.1.3}{Equation\nobreakspace 1.3\null } is cartesian if and only if $\Map(P,B)\to\Map(A,B)\times_{\Map(A,Q)}\Map(P,Q)$ is an equivalence on fibres over every $u\in\Map(A,B)$.
These fibres are naturally $\Map_{\cC_{A/}}((P,a),(B,u))$ and $\Map_{\cC_{A/}}((P,a),(Q,bu))$ with the induced map given by postcomposition with $b$.
Equivalence for every $u$ is the reformulation of $a\perp b$ in \cite[{dual of Corollary~9.6.6.25, \href{https://kerodon.net/tag/04NY}{Tag\nobreakspace 04NY}}]{Lur18}.
\end{proof}

\begin{definition}[Inert functors]
\label{def:cells-conduche}
Let $n\geq0$, and let $S_n$ be the finite set of morphisms of $\Catn{n}$
\[
  S_n=\{\walkingid\colon c_k\to c_{k-1}\ :\ 1\leq k\leq n\}
  \cup\{\nabla_{i,k}\colon c_k\to c_k\amalg_{c_i}c_k\ :\ 0\leq i<k\leq n\}
\]
of \lk{notation.1.1.10}{Notation\nobreakspace 1.1.10\null }.
A functor $f\colon C\to D$ in $\Catn{n}$ is \emph{inert} if $s\perp f$ for every $s\in S_n$ (\lk{definition.1.2.1}{Definition\nobreakspace 1.2.1\null }), that is, $\Inert=S_n^\perp$.
Write $C\inertto D$ for an inert functor and $(\Catn{n})^{\Inert}_{/D}\hookrightarrow(\Catn{n})_{/D}$ for the full subcategory spanned by the inert functors $C\inertto D$.
For every full subcategory $\cA\hookrightarrow\Catn{n}$, write $\cA^{\Inert}\to\cA$ for the wide subcategory spanned by the inert functors in $\cA$ (\cite[{Corollary~4.1.2.12, \href{https://kerodon.net/tag/01CR}{Tag\nobreakspace 01CR}}]{Lur18}, \cite[{Definition~4.1.2.13, \href{https://kerodon.net/tag/01CS}{Tag\nobreakspace 01CS}}]{Lur18}).
\end{definition}

\begin{notation}[Inert mapping spaces]
\label{not:cells-inert-mapping-spaces}
For $C,D\in\Catn{n}$, write $\Map^{\Inert}(C,D)\subseteq\Map(C,D)$ for the union of components consisting of inert functors (\lk{definition.1.2.11}{Definition\nobreakspace 1.2.11\null }).
\end{notation}

\begin{definition}[Active functors]
\label{def:pasting-orthogonal-marks}
A functor $a\colon A\to P$ in $\Catn{n}$ is \emph{active} if $a\perp b$ for every inert functor $b\colon B\inertto Q$ (\lk{definition.1.2.11}{Definition\nobreakspace 1.2.11\null }), that is, $\Act={}^\perp\Inert$.
Write $A\actto P$ for an active functor and $(\Catn{n})^{\Act}_{A/}\hookrightarrow(\Catn{n})_{A/}$ for the full subcategory spanned by the active functors $A\actto P$.
\end{definition}

To test whether a functor $f$ is inert, it suffices to test the top-dimensional walking compositions $\nabla_{i,n}$ (\lk{proposition.1.2.14}{Proposition\nobreakspace 1.2.14\null }).
For $i<k<n$, the walking composition $\nabla_{i,k}$ is a retract of $\nabla_{i,n}$, so $\nabla_{i,n}\perp f$ implies $\nabla_{i,k}\perp f$.
For $1\leq k\leq n$, the unit $\walkingid\colon c_k\to c_{k-1}$ is a retract of $r^-_{k-1,k}$, and $\nabla_{k-1,k}\perp f$ implies $r^-_{k-1,k}\perp f$ by left cancellation in $r^-_{k-1,k}\nabla_{k-1,k}=\id_{c_k}$.

\needspace{6\baselineskip}
\begin{proposition}[Top-dimensional walking compositions detect inert functors]
\label{prop:cells-top-binary-tests}
Let $n\geq0$.
A functor $f\colon C\to D$ in $\Catn{n}$ is inert (\lk{definition.1.2.11}{Definition\nobreakspace 1.2.11\null }) if and only if for every $0\leq i<n$, \lk{equation.1.3}{Equation\nobreakspace 1.3\null } is cartesian for $a=\nabla_{i,n}$ and $b=f$.
\end{proposition}
\begin{proof}[prf:cells-top-binary-tests]
Necessity holds because $\{\nabla_{i,n}\ :\ 0\leq i<n\}\subseteq S_n$ (\lk{definition.1.2.11}{Definition\nobreakspace 1.2.11\null }).
For $n=0$, both sets are empty and sufficiency is vacuous.
Assume $n\geq1$ and suppose that for every $0\leq i<n$, $\nabla_{i,n}\perp f$ (\lk{lemma.1.2.10}{Lemma\nobreakspace 1.2.10\null }).

\emph{Step~1: lower walking compositions lie in ${}^\perp\{f\}$.}
Fix $0\leq i<k<n$, and put $s=\sigma_k^-\colon c_k\to c_n$ and $p=\walkingid^{n-k}\colon c_n\to c_k$ in $\Theta_n$ (\lk{notation.1.1.10}{Notation\nobreakspace 1.1.10\null }).
By \lk{section*.63}{Proposition\nobreakspace 1.1.28\null \nobreakspace\textup{{\textup  {(iii)}}\null }\nobreakspace\textup{{\textup  {(a)}}\null }} and \lk{section*.64}{Proposition\nobreakspace 1.1.28\null \nobreakspace\textup{{\textup  {(iii)}}\null }\nobreakspace\textup{{\textup  {(b)}}\null }}, we have $ps=\id_{c_k}$, and for each $\epsilon\in\{-,+\}$, $s\sigma_i^\epsilon=\sigma_i^\epsilon$ and $p\sigma_i^\epsilon=\sigma_i^\epsilon$.
By \lk{section*.65}{Proposition\nobreakspace 1.1.28\null \nobreakspace\textup{{\textup  {(iii)}}\null }\nobreakspace\textup{{\textup  {(c)}}\null }} and \lk{section*.68}{Proposition\nobreakspace 1.1.28\null \nobreakspace\textup{{\textup  {(iii)}}\null }\nobreakspace\textup{{\textup  {(f)}}\null }}, the diagram
\[
  \dg{22}{207.92337pt}{27.30399pt}{27.12805pt}
\]
commutes in the ordinary $1$-category $\Theta_n$, with horizontal composites $\id_{c_k}$ and $\id_{c_k\amalg_{c_i}c_k}$.
Passing along $\Theta_n\hookrightarrow\Catn{n}$ (\lk{section*.50}{Proposition\nobreakspace 1.1.21\null \nobreakspace\textup{{\textup  {(i)}}\null }}) exhibits $\nabla_{i,k}$ as a retract of $\nabla_{i,n}$ in $\Fun([1],\Catn{n})$.
Because ${}^\perp\{f\}$ is closed under retracts (\lk{proposition.1.2.2}{Proposition\nobreakspace 1.2.2\null }), we obtain $\nabla_{i,k}\perp f$.

\emph{Step~2: units lie in ${}^\perp\{f\}$.}
Fix $1\leq k\leq n$.
By hypothesis when $k=n$ and by Step~1 when $k<n$, we have $\nabla_{k-1,k}\in{}^\perp\{f\}$.
Since $r_{k-1,k}^-\circ\nabla_{k-1,k}=\id_{c_k}\in{}^\perp\{f\}$ (\lk{section*.66}{Proposition\nobreakspace 1.1.28\null \nobreakspace\textup{{\textup  {(iii)}}\null }\nobreakspace\textup{{\textup  {(d)}}\null }}), left cancellation of ${}^\perp\{f\}$ (\lk{proposition.1.2.2}{Proposition\nobreakspace 1.2.2\null }) gives $r_{k-1,k}^-\in{}^\perp\{f\}$.
Consider the diagram in the ordinary $1$-category $\Theta_n$:
\[
  \dg{23}{187.28317pt}{31.2931pt}{30.83736pt}
\]
By \lk{notation.1.1.10}{Notation\nobreakspace 1.1.10\null } and \lk{section*.64}{Proposition\nobreakspace 1.1.28\null \nobreakspace\textup{{\textup  {(iii)}}\null }\nobreakspace\textup{{\textup  {(b)}}\null }}, the horizontal composites are $r_{k-1,k}^+\circ\mathrm{in}_1=\id_{c_k}$ and $\walkingid\circ\sigma_{k-1}^-=\id_{c_{k-1}}$, and the left square commutes because $r_{k-1,k}^-\circ\mathrm{in}_1=\sigma_{k-1}^-\circ\walkingid$.
The right square commutes on both pushout summands of $c_k\amalg_{c_{k-1}}c_k$:
\begin{equations*}[rL1rL]
  \walkingid\circ r_{k-1,k}^+\circ\mathrm{in}_1&=\walkingid, &
  \walkingid\circ r_{k-1,k}^-\circ\mathrm{in}_1&=\walkingid\circ\sigma_{k-1}^-\circ\walkingid=\walkingid,\\
  \walkingid\circ r_{k-1,k}^+\circ\mathrm{in}_2&=\walkingid\circ\sigma_{k-1}^+\circ\walkingid=\walkingid, &
  \walkingid\circ r_{k-1,k}^-\circ\mathrm{in}_2&=\walkingid.
\end{equations*}
Passing along $\Theta_n\hookrightarrow\Catn{n}$ (\lk{section*.50}{Proposition\nobreakspace 1.1.21\null \nobreakspace\textup{{\textup  {(i)}}\null }}) exhibits $\walkingid\colon c_k\to c_{k-1}$ as a retract of $r_{k-1,k}^-$ in $\Fun([1],\Catn{n})$.
Closure of ${}^\perp\{f\}$ under retracts (\lk{proposition.1.2.2}{Proposition\nobreakspace 1.2.2\null }) gives $\walkingid\in{}^\perp\{f\}$.

Combining the hypothesis with Steps~1 and~2 shows that $S_n\subseteq{}^\perp\{f\}$, so $f$ is inert (\lk{definition.1.2.11}{Definition\nobreakspace 1.2.11\null }, \lk{lemma.1.2.10}{Lemma\nobreakspace 1.2.10\null }).
\end{proof}

\begin{proposition}[The active--inert factorization system]
\label{prop:cells-ofs}
Let $n\geq0$.
The pair $(\Act,\Inert)$ of \lk{definition.1.2.13}{Definition\nobreakspace 1.2.13\null } and~\lk{definition.1.2.11}{Definition\nobreakspace 1.2.11\null } is a factorization system on $\Catn{n}$ in the sense of \lk{definition.1.2.1}{Definition\nobreakspace 1.2.1\null }: every functor $f$ admits a factorization $f\simeq m\circ a$ with $a$ active and $m$ inert.
Moreover:
\begin{enumerate}[label=\textup{(\roman*)}]
  \item\ilb{item:cells-ofs-generation-active-class}
    $\Act$ is the smallest class of morphisms of $\Catn{n}$ containing $S_n$ and all equivalences and closed under composition, small colimits in $\Fun([1],\Catn{n})$, and cobase change.
  \item\ilb{item:cells-ofs-composition-retracts-equivalence-closure}
    $\Act$ and $\Inert$ contain all equivalences and are closed under composition, retracts, and equivalence in $\Fun([1],\Catn{n})$.
  \item\ilb{item:cells-ofs-limits-base-change-preserve-inert-maps}
    $\Inert$ is closed under small limits in $\Fun([1],\Catn{n})$ and under base change.
  \item\ilb{item:cells-ofs-cancellation-factorization-classes}
    Let $f\colon X\to Y$ and $g\colon Y\to Z$ be functors: if $f,gf\in\Act$ then $g\in\Act$, and if $g,gf\in\Inert$ then $f\in\Inert$.
  \item\ilb{item:cells-ofs-simultaneously-active-inert-maps-equivalences}
    A functor is both active and inert if and only if it is an equivalence.
  \item\ilb{item:cells-ofs-contractible-active-inert-factorizations}
    Let $\Fun'([2],\Catn{n})\hookrightarrow\Fun([2],\Catn{n})$ be the full subcategory of diagrams $X\xactto[a]Y\xinertto[m]Z$ with $a\in\Act$ and $m\in\Inert$.
    Restriction along $d^1\colon[1]\to[2]$ ($0\mapsto0$, $1\mapsto2$) is a trivial Kan fibration
    \[
      d^1\colon\Fun'([2],\Catn{n})\xrightarrow{\ \simeq\ }\Fun([1],\Catn{n}).
    \]
    In particular, the space of sections of $d^1$ is contractible; choosing a section
    \[
      \Fun([1],\Catn{n})\longrightarrow\Fun'([2],\Catn{n})
    \]
    fixes a globally functorial active--inert factorization of every arrow, unique up to contractible choice.
\end{enumerate}
\end{proposition}
\begin{proof}[prf:cells-ofs]
By \lk{definition.1.2.11}{Definition\nobreakspace 1.2.11\null } and \lk{definition.1.2.13}{Definition\nobreakspace 1.2.13\null }, $\Inert=S_n^\perp$ and $\Act={}^\perp(S_n^\perp)$.
Let $\overline S$ be the smallest saturated class in the presentable $\infty$-category $\Catn{n}$ (\lk{convention.1.1.7}{Convention\nobreakspace 1.1.7\null }) containing the finite set $S_n$.
By \lk{proposition.1.2.6}{Proposition\nobreakspace 1.2.6\null } and \lk{proposition.1.2.7}{Proposition\nobreakspace 1.2.7\null }, $(\overline S,\overline S^\perp)$ is a factorization system and ${}^\perp(S_n^\perp)$ is saturated.
Since $S_n\subseteq\overline S\subseteq{}^\perp(S_n^\perp)$, taking right orthogonals gives $\overline S^\perp=S_n^\perp=\Inert$, and \lk{proposition.1.2.4}{Proposition\nobreakspace 1.2.4\null } gives $\overline S={}^\perp(\overline S^\perp)=\Act$, proving the first assertion and~\lk{section*.83}{\textup{{\textup  {(i)}}\null }}.
Assertions~\lk{section*.84}{\textup{{\textup  {(ii)}}\null }}--\lk{section*.86}{\textup{{\textup  {(iv)}}\null }} and~\lk{section*.88}{\textup{{\textup  {(vi)}}\null }} follow from \lk{proposition.1.2.2}{Proposition\nobreakspace 1.2.2\null }, \lk{proposition.1.2.4}{Proposition\nobreakspace 1.2.4\null } and \lk{proposition.1.2.5}{Proposition\nobreakspace 1.2.5\null }.
For~\lk{section*.84}{\textup{{\textup  {(ii)}}\null }}, note that equivalent arrows of $\Fun([1],\Catn{n})$ are retracts of each other.
For~\lk{section*.88}{\textup{{\textup  {(vi)}}\null }}, the space of sections of the trivial Kan fibration $d^1\colon\Fun'([2],\Catn{n})\xrightarrow{\simeq}\Fun([1],\Catn{n})$ of \lk{proposition.1.2.5}{Proposition\nobreakspace 1.2.5\null } is contractible, and choosing one section fixes the globally functorial active--inert factorization.
For~\lk{section*.87}{\textup{{\textup  {(v)}}\null }}, equivalences lie in $\Act\cap\Inert$ by~\lk{section*.84}{\textup{{\textup  {(ii)}}\null }}; conversely, if $f\colon X\to Y$ lies in $\Act\cap\Inert$, cartesianness of \lk{equation.1.3}{Equation\nobreakspace 1.3\null } for $a=b=f$ (\lk{lemma.1.2.10}{Lemma\nobreakspace 1.2.10\null }) lifts $(\id_X,\id_Y)$ (with constant path at $f$) to an inverse $r\colon Y\to X$ with $rf\simeq\id_X$ and $fr\simeq\id_Y$.
\end{proof}

\begin{corollary}[Closure properties of active functors]
\label{cor:cells-active-closure}
Let $n\geq0$.
\begin{enumerate}[label=\textup{(\roman*)}]
  \item\ilb{item:pasting-orthogonal-marks-active-maps-closed-colimits-cobase-change}
    Active functors of $\Catn{n}$ are closed under composition, small colimits in $\Fun([1],\Catn{n})$, and cobase change.
  \item\ilb{item:pasting-orthogonal-marks-globular-identity-collapses-active}
    The elements of $S_n$ and their composites are active; in particular, $\walkingid^{\ell}\colon c_j\actto c_{j-\ell}$ is active for $0\leq\ell\leq j\leq n$.
\end{enumerate}
\end{corollary}
\begin{proof}[prf:cells-active-closure]
Both assertions are contained in \lk{proposition.1.2.15}{Proposition\nobreakspace 1.2.15\null }\lk{section*.83}{\textup{{\textup  {(i)}}\null }}--\lk{section*.84}{\textup{{\textup  {(ii)}}\null }}.
\end{proof}

\begin{lemma}[Change of dimension for inert functors]
\label{lem:cells-dimension}
Let $0\leq k\leq n$.
\begin{enumerate}[label=\textup{(\roman*)}]
  \item\ilb{item:cells-dimension-truncation-preserves-inert-maps}
    If $f$ is an inert functor of $\Catn{n}$, then $f_{\leq k}$ is an inert functor of $\Catn{k}$.
  \item\ilb{item:cells-dimension-inertness-independent-ambient}
    A functor of $\Catn{k}$ is inert in $\Catn{k}$ if and only if it is inert in $\Catn{n}$.
  \item\ilb{item:cells-dimension-maps-spaces-inert}
    Every map of spaces is an inert functor of $\Catn{n}$.
\end{enumerate}
\end{lemma}
\begin{proof}[prf:cells-dimension]
Write $\iota\colon\Catn{k}\hookrightarrow\Catn{n}$ for the inclusion with $\tau_{\leq k}\dashv\iota\dashv(-)_{\leq k}$ (\lk{section*.54}{Proposition\nobreakspace 1.1.24\null \nobreakspace\textup{{\textup  {(i)}}\null }}), so $\tau_{\leq k}\iota\simeq\id_{\Catn{k}}$ and $(\iota(-))_{\leq k}\simeq\id_{\Catn{k}}$ (\lk{section*.72}{Lemma\nobreakspace 1.1.29\null \nobreakspace\textup{{\textup  {(iii)}}\null }}).
For every $s\in S_k$, the arrow $\iota(s)$ is equivalent in $\Fun([1],\Catn{n})$ to an element of $S_n$ (\lk{section*.71}{Lemma\nobreakspace 1.1.29\null \nobreakspace\textup{{\textup  {(ii)}}\null }}).

\emph{Assertion~\lk{section*.93}{\textup{{\textup  {(i)}}\null }}.}
If $f$ is inert in $\Catn{n}$, then for every $s\in S_k$ we have $\iota(s)\perp f$ (\lk{definition.1.2.11}{Definition\nobreakspace 1.2.11\null }, \lk{proposition.1.2.2}{Proposition\nobreakspace 1.2.2\null }), so $s\perp f_{\leq k}$ by \lk{proposition.1.2.3}{Proposition\nobreakspace 1.2.3\null }.
Hence $f_{\leq k}$ is inert in $\Catn{k}$.

\emph{Assertion~\lk{section*.94}{\textup{{\textup  {(ii)}}\null }}.}
Let $f$ be a morphism of $\Catn{k}$.
If $\iota(f)$ is inert in $\Catn{n}$, then $f\simeq(\iota f)_{\leq k}$ is inert in $\Catn{k}$ by~\lk{section*.93}{\textup{{\textup  {(i)}}\null }}.
Conversely, assume $f$ is inert in $\Catn{k}$.
If $n=0$, then $k=0$ and $\iota=\id_{\Spa}$, so there is nothing to prove.
Assume $n\geq1$.
By \lk{proposition.1.2.14}{Proposition\nobreakspace 1.2.14\null }, \lk{lemma.1.2.10}{Lemma\nobreakspace 1.2.10\null }, and \lk{proposition.1.2.3}{Proposition\nobreakspace 1.2.3\null }, $\iota(f)$ is inert in $\Catn{n}$ if and only if for every $0\leq i<n$, $\tau_{\leq k}(\nabla_{i,n})\perp f$.
Fix $0\leq i<n$.
\begin{enumerate}[label=\textup{(\alph*)}]
  \item
    Suppose $k\leq i<n$.
    Then $\tau_{\leq k}(\walkingid^{n-i})$ is an equivalence (\lk{section*.55}{Proposition\nobreakspace 1.1.24\null \nobreakspace\textup{{\textup  {(ii)}}\null }}), so the identities $\walkingid^{n-i}\sigma_i^\epsilon=\id_{c_i}$ ($\epsilon\in\{-,+\}$, \lk{section*.64}{Proposition\nobreakspace 1.1.28\null \nobreakspace\textup{{\textup  {(iii)}}\null }\nobreakspace\textup{{\textup  {(b)}}\null }}) imply that $\tau_{\leq k}(\sigma_i^-)$ and $\tau_{\leq k}(\sigma_i^+)$ are equivalences.
    Because the left adjoint $\tau_{\leq k}$ preserves the pushout $c_n\amalg_{c_i}c_n$ (\lk{section*.50}{Proposition\nobreakspace 1.1.21\null \nobreakspace\textup{{\textup  {(i)}}\null }}, \cite[{Corollary~7.1.4.28, \href{https://kerodon.net/tag/02KE}{Tag\nobreakspace 02KE}}]{Lur18}), $\tau_{\leq k}(\mathrm{in}_1)$ is a cobase change of $\tau_{\leq k}(\sigma_i^-)$ and hence an equivalence.
    The identities $r_{i,n}^+\mathrm{in}_1=\id_{c_n}$ (\lk{notation.1.1.10}{Notation\nobreakspace 1.1.10\null }) and $r_{i,n}^+\nabla_{i,n}=\id_{c_n}$ (\lk{section*.66}{Proposition\nobreakspace 1.1.28\null \nobreakspace\textup{{\textup  {(iii)}}\null }\nobreakspace\textup{{\textup  {(d)}}\null }}) therefore show that $\tau_{\leq k}(r_{i,n}^+)$ and $\tau_{\leq k}(\nabla_{i,n})$ are equivalences, so $\tau_{\leq k}(\nabla_{i,n})\perp f$ (\lk{proposition.1.2.2}{Proposition\nobreakspace 1.2.2\null }).
  \item
    Suppose $0\leq i<k$.
    Then $0\leq n-k<n-i$, so \lk{section*.68}{Proposition\nobreakspace 1.1.28\null \nobreakspace\textup{{\textup  {(iii)}}\null }\nobreakspace\textup{{\textup  {(f)}}\null }} gives $(\walkingid^{n-k}\amalg_{c_i}\walkingid^{n-k})\nabla_{i,n}=\nabla_{i,k}\walkingid^{n-k}$ in $\Theta_n$.
    Applying the colimit-preserving functor $\tau_{\leq k}$ yields a commutative square in $\Catn{k}$ whose vertical arrows $\tau_{\leq k}(\walkingid^{n-k})$ and $\tau_{\leq k}(\walkingid^{n-k})\amalg_{\id_{c_i}}\tau_{\leq k}(\walkingid^{n-k})$ are equivalences (\lk{section*.55}{Proposition\nobreakspace 1.1.24\null \nobreakspace\textup{{\textup  {(ii)}}\null }}).
    Therefore $\tau_{\leq k}(\nabla_{i,n})\simeq\tau_{\leq k}(\iota\nabla_{i,k})\simeq\nabla_{i,k}\in S_k$ in $\Fun([1],\Catn{k})$, so $\tau_{\leq k}(\nabla_{i,n})\perp f$ (\lk{proposition.1.2.2}{Proposition\nobreakspace 1.2.2\null }).
\end{enumerate}
Hence $\iota(f)$ is inert in $\Catn{n}$.

\emph{Assertion~\lk{section*.95}{\textup{{\textup  {(iii)}}\null }}.}
Because $S_0=\varnothing$, every map in $\Catn{0}=\Spa$ is inert in $\Catn{0}$, and hence inert in $\Catn{n}$ by~\lk{section*.94}{\textup{{\textup  {(ii)}}\null }} at $k=0$.
\end{proof}

\begin{lemma}[Change of dimension for active functors]
\label{lem:pasting-orthogonal-marks}
Let $0\leq k\leq n$.
\begin{enumerate}[label=\textup{(\roman*)}]
  \item\ilb{item:pasting-orthogonal-marks-activeness-independent-ambient-dimension}
    A functor of $\Catn{k}$ is active in $\Catn{k}$ if and only if it is active in $\Catn{n}$.
  \item\ilb{item:pasting-orthogonal-marks-truncation-preserves-active-maps}
    If $a$ is an active functor of $\Catn{n}$, then $\tau_{\leq k}(a)$ is an active functor of $\Catn{k}$.
\end{enumerate}
\end{lemma}
\begin{proof}[prf:pasting-orthogonal-marks]
Write $\iota\colon\Catn{k}\hookrightarrow\Catn{n}$ for the inclusion with $\tau_{\leq k}\dashv\iota\dashv(-)_{\leq k}$ (\lk{section*.54}{Proposition\nobreakspace 1.1.24\null \nobreakspace\textup{{\textup  {(i)}}\null }}).

\emph{Assertion~\lk{section*.97}{\textup{{\textup  {(i)}}\null }}.}
Let $a$ be active in $\Catn{k}$ and let $b$ be inert in $\Catn{n}$.
By \lk{proposition.1.2.3}{Proposition\nobreakspace 1.2.3\null }, $\iota(a)\perp b$ if and only if $a\perp b_{\leq k}$, which holds since $b_{\leq k}$ is inert by \lk{section*.93}{Lemma\nobreakspace 1.2.17\null \nobreakspace\textup{{\textup  {(i)}}\null }}.
Hence $\iota(a)$ is active in $\Catn{n}$.
Conversely, let $\iota(a)$ be active in $\Catn{n}$ and let $b$ be inert in $\Catn{k}$.
Then $\iota(b)$ is inert in $\Catn{n}$ (\lk{section*.94}{Lemma\nobreakspace 1.2.17\null \nobreakspace\textup{{\textup  {(ii)}}\null }}), so $\iota(a)\perp\iota(b)$, and hence $a\perp b$ by full faithfulness of $\iota$.
Thus $a$ is active in $\Catn{k}$.

\emph{Assertion~\lk{section*.98}{\textup{{\textup  {(ii)}}\null }}.}
Let $a$ be active in $\Catn{n}$ and let $b$ be inert in $\Catn{k}$.
Then $\iota(b)$ is inert in $\Catn{n}$ (\lk{section*.94}{Lemma\nobreakspace 1.2.17\null \nobreakspace\textup{{\textup  {(ii)}}\null }}), so $a\perp\iota(b)$, and hence $\tau_{\leq k}(a)\perp b$ by \lk{proposition.1.2.3}{Proposition\nobreakspace 1.2.3\null }.
Thus $\tau_{\leq k}(a)$ is active in $\Catn{k}$.
\end{proof}

\section{Supports and low dimensions}\label{sec:cells-supports}

\begin{definition}[Supports]
\label{def:cells-support}
Let $x\colon X\to C$ be a functor in $\Catn{n}$.
A \emph{support} of $x$ is a factorization
\[
  X\xactto[s_x]\Supp(x)\xinertto[j_x]C,
  \qquad j_x\circ s_x\simeq x,
\]
with $s_x$ active and $j_x$ inert.
For a $k$-cell $x\colon c_k\to C$, the pair $(\Supp(x),s_x)$ is the \emph{marked support} of $x$ and $s_x$ is its \emph{mark}.
\end{definition}

\begin{notation}[Functorial supports]
\label{not:cells-support-object}
Choosing one section of the trivial Kan fibration $d^1\colon\Fun'([2],\Catn{n})\xrightarrow{\simeq}\Fun([1],\Catn{n})$ of \lk{section*.88}{Proposition\nobreakspace 1.2.15\null \nobreakspace\textup{{\textup  {(vi)}}\null }} assigns to every functor $x\colon X\to C$ a support $X\xactto[s_x]\Supp(x)\xinertto[j_x]C$ (\lk{definition.1.3.1}{Definition\nobreakspace 1.3.1\null }), globally functorial in $x$ and unique up to contractible choice; write $\Supp(x)$ for its middle object.
\end{notation}

\begin{lemma}[Functorial inert images]
\label{lem:cells-functorial-inert-images}
Let $\cC$ be an $\infty$-category equipped with a factorization system $(\Act,\Inert)$ in the sense of \lk{definition.1.2.1}{Definition\nobreakspace 1.2.1\null }, and let $Z\in\cC$.
Then $(\cC^{\Inert})_{/Z}\hookrightarrow\cC_{/Z}$ is a reflective full subcategory whose reflection units lie in $\Act$.
Moreover, choosing one section of the trivial Kan fibration $d^1\colon\Fun'([2],\cC)\xrightarrow{\simeq}\Fun([1],\cC)$ of \lk{proposition.1.2.5}{Proposition\nobreakspace 1.2.5\null } restricts over $Z$ to a reflection functor with active units, unique up to contractible choice and globally functorial in arrows of $\cC$.
\end{lemma}
\begin{proof}[prf:cells-functorial-inert-images]
This reflection is the fibre over $Z$ of \lk{proposition.1.2.8}{Proposition\nobreakspace 1.2.8\null }.
By right cancellation (\lk{proposition.1.2.2}{Proposition\nobreakspace 1.2.2\null }), every arrow in $\cC_{/Z}$ between objects in $\Inert$ lies in $\Inert$, so $(\cC^{\Inert})_{/Z}\hookrightarrow\cC_{/Z}$ is full.
Let $f\colon X\to Z$ be an object of $\cC_{/Z}$ with factorization $X\xactto[a_f]Y\xinertto[m]Z$, and let $(W,r)\in(\cC^{\Inert})_{/Z}$.
Taking vertical fibres over $m$ in the square \lk{equation.1.3}{Equation\nobreakspace 1.3\null } for $a_f\perp r$ (\lk{lemma.1.2.10}{Lemma\nobreakspace 1.2.10\null }) shows that the map
\[
  a_f^*\colon\Map_{\cC_{/Z}}\bigl((Y,m),(W,r)\bigr)\longrightarrow\Map_{\cC_{/Z}}\bigl((X,f),(W,r)\bigr)
\]
is an equivalence.
By \cite[{Proposition~6.2.2.19, \href{https://kerodon.net/tag/02FA}{Tag\nobreakspace 02FA}}]{Lur18}, $(\cC^{\Inert})_{/Z}\hookrightarrow\cC_{/Z}$ admits a left adjoint whose unit components are active.
Since $\Act$ and $\Inert$ are orthogonals, they contain the equivalences and are stable under equivalence (\lk{proposition.1.2.4}{Proposition\nobreakspace 1.2.4\null }, \lk{proposition.1.2.2}{Proposition\nobreakspace 1.2.2\null }); so a section of the trivial Kan fibration $d^1\colon\Fun'([2],\cC)\xrightarrow{\simeq}\Fun([1],\cC)$ of \lk{proposition.1.2.5}{Proposition\nobreakspace 1.2.5\null } restricts on target-$Z$ fibres $\Fun'([2],\cC)_Z\xrightarrow{\simeq}\cC_{/Z}$ to this reflection functor with active units, fixing global functoriality uniquely up to contractible choice.
\end{proof}

\begin{notation}[The inert-image functor]
\label{not:cells-inert-image}
In the setting of \lk{lemma.1.3.3}{Lemma\nobreakspace 1.3.3\null }, fix a section of $d^1\colon\Fun'([2],\cC)\xrightarrow{\simeq}\Fun([1],\cC)$, and write
\[
  \im_Z\colon\cC_{/Z}\longrightarrow(\cC^{\Inert})_{/Z}
\]
for the resulting reflection functor and $a_f\colon(X,f)\to\im_Z(f)$ for its active unit at $(X,f)\in\cC_{/Z}$.
For $\cC=\Catn{n}$ we use the section fixed in \lk{notation.1.3.2}{Notation\nobreakspace 1.3.2\null }, so that $\im_Z(f)=(\Supp(f),j_f)$ and $a_f=s_f$.
\end{notation}

\begin{lemma}[Supports under composition]
\label{lem:cells-support-composition}
Let $x\colon X\to C$ be a functor in $\Catn{n}$ with support $X\xactto[s_x]\Supp(x)\xinertto[j_x]C$ (\lk{definition.1.3.1}{Definition\nobreakspace 1.3.1\null }).
\begin{enumerate}[label=\textup{(\roman*)}]
  \item\ilb{item:cells-support-composition-active-precomposition}
    For every active functor $a\colon X'\actto X$, $X'\xactto[s_xa]\Supp(x)\xinertto[j_x]C$ is a support of $xa$.
  \item\ilb{item:cells-support-composition-inert-postcomposition}
    For every inert functor $m\colon C\inertto D$, $X\xactto[s_x]\Supp(x)\xinertto[mj_x]D$ is a support of $mx$.
\end{enumerate}
\end{lemma}
\begin{proof}[prf:cells-support-composition]
For~\lk{section*.101}{\textup{{\textup  {(i)}}\null }}, $s_xa$ is active by \lk{section*.84}{Proposition\nobreakspace 1.2.15\null \nobreakspace\textup{{\textup  {(ii)}}\null }} and $j_x(s_xa)\simeq xa$.
For~\lk{section*.102}{\textup{{\textup  {(ii)}}\null }}, $mj_x$ is inert by the same clause and $(mj_x)s_x\simeq mx$.
\end{proof}

\needspace{4\baselineskip}
\begin{proposition}[Supports into spaces]
\label{prop:cells-supports-into-spaces}
Let $n\geq0$.
\begin{enumerate}[label=\textup{(\roman*)}]
  \item\ilb{item:cells-supports-into-spaces-inert-maps}
    A functor $x\colon X\to W$ in $\Catn{n}$ with target $W\in\Spa\hookrightarrow\Catn{n}$ is inert if and only if $X\in\Spa$.
  \item\ilb{item:cells-supports-into-spaces-groupoid-completion-unit-active}
    For every $X\in\Catn{n}$, the unit $\eta_X\colon X\actto\abs{X}$ of groupoid completion (\lk{notation.1.1.31}{Notation\nobreakspace 1.1.31\null }) is active.
  \item\ilb{item:cells-supports-into-spaces-support-space-via-groupoid-completion}
    For every $x\colon X\to W$ with $W\in\Spa$, let $\abs{x}\colon\abs{X}\to W$ be the map of spaces adjoint to $x$.
    Then the factorization $X\xactto[\eta_X]\abs{X}\xinertto[\abs{x}]W$ is a support of $x$.
  \item\ilb{item:cells-supports-into-spaces-active-maps-induce-equivalences-classifying}
    Every active functor $a\colon X\actto Y$ in $\Catn{n}$ induces an equivalence $\abs{a}\colon\abs{X}\xrightarrow{\simeq}\abs{Y}$ in $\Spa$.
\end{enumerate}
\end{proposition}
\begin{proof}[prf:cells-supports-into-spaces]
\emph{Assertion~\lk{section*.104}{\textup{{\textup  {(i)}}\null }}.}
Every map between spaces is inert by \lk{section*.95}{Lemma\nobreakspace 1.2.17\null \nobreakspace\textup{{\textup  {(iii)}}\null }}.
Conversely, suppose $x\colon X\inertto W$ is inert with $W\in\Spa$.
For every $1\leq k\leq n$, since $x$ is inert, the square \lk{equation.1.3}{Equation\nobreakspace 1.3\null } for $a=\walkingid\colon c_k\to c_{k-1}$ and $b=x$ is cartesian (\lk{definition.1.2.11}{Definition\nobreakspace 1.2.11\null }, \lk{lemma.1.2.10}{Lemma\nobreakspace 1.2.10\null }).
Its bottom map $\walkingid^*\colon\Map(c_{k-1},W)\to\Map(c_k,W)$ is an equivalence by \lk{lemma.1.1.32}{Lemma\nobreakspace 1.1.32\null }, hence so is its top map $\walkingid^*\colon\Map(c_{k-1},X)\to\Map(c_k,X)$.
Composing shows that $(\walkingid^k)^*\colon\Map(c_0,X)\to\Map(c_k,X)$ is an equivalence for every $0\leq k\leq n$.
The map $(\walkingid^k)^*$ is also an equivalence for the space $X_{\leq0}$, by \lk{section*.61}{Proposition\nobreakspace 1.1.28\null \nobreakspace\textup{{\textup  {(ii)}}\null }}, and the counit $X_{\leq0}\to X$ induces an equivalence on $0$-cells by \lk{section*.72}{Lemma\nobreakspace 1.1.29\null \nobreakspace\textup{{\textup  {(iii)}}\null }}.
By naturality, the counit induces equivalences on $\Map(c_k,-)$ for all $0\leq k\leq n$, hence is an equivalence by \lk{section*.3079}{Theorem\nobreakspace A.3.8\null \nobreakspace\textup{{\textup  {(iii)}}\null }}.
Thus $X\in\Spa$.

\emph{Assertion~\lk{section*.107}{\textup{{\textup  {(iv)}}\null }}.}
Let $a\colon X\actto Y$ be active and let $Z\in\Spa$.
The terminal map $Z\to\{\bullet\}$ is inert by \lk{section*.95}{Lemma\nobreakspace 1.2.17\null \nobreakspace\textup{{\textup  {(iii)}}\null }}.
Orthogonality (\lk{definition.1.2.13}{Definition\nobreakspace 1.2.13\null }, \lk{lemma.1.2.10}{Lemma\nobreakspace 1.2.10\null }) gives the natural equivalences
\[
  \Map(\abs{Y},Z)\simeq\Map(Y,Z)\xrightarrow[\simeq]{a^*}\Map(X,Z)\simeq\Map(\abs{X},Z).
\]
By Yoneda \cite[{Theorem~8.3.3.13, \href{https://kerodon.net/tag/03NJ}{Tag\nobreakspace 03NJ}}]{Lur18}, $\abs{a}\colon\abs{X}\to\abs{Y}$ is an equivalence.

\emph{Assertions~\lk{section*.106}{\textup{{\textup  {(iii)}}\null }} and~\lk{section*.105}{\textup{{\textup  {(ii)}}\null }}.}
Let $x\colon X\to W$ be a functor with $W\in\Spa$, and take its support $X\xactto[s]S\xinertto[j]W$ (\lk{definition.1.3.1}{Definition\nobreakspace 1.3.1\null }).
By~\lk{section*.104}{\textup{{\textup  {(i)}}\null }}, we have $S\in\Spa$.
Let $e\colon\abs{X}\to S$ be the map of spaces adjoint to $s$, so that $e\eta_X\simeq s$ (\lk{notation.1.1.31}{Notation\nobreakspace 1.1.31\null }).
Under $\abs{S}\simeq S$ it is the map $\abs{s}$, hence an equivalence by~\lk{section*.107}{\textup{{\textup  {(iv)}}\null }}.
By adjunction, the equivalence $js\simeq x$ corresponds to an equivalence $je\simeq\abs{x}$.
Thus $e$ identifies the factorizations
\[
  X\xrightarrow{\ \eta_X\ }\abs{X}\xrightarrow{\ \abs{x}\ }W
  \qquad\text{and}\qquad
  X\xactto[s]S\xinertto[j]W
\]
in the fibre over $x$ of the restriction $d^1\colon\Fun([2],\Catn{n})\to\Fun([1],\Catn{n})$.
By \lk{section*.84}{Proposition\nobreakspace 1.2.15\null \nobreakspace\textup{{\textup  {(ii)}}\null }}, $\eta_X$ is active and $\abs{x}$ is inert.
This proves~\lk{section*.106}{\textup{{\textup  {(iii)}}\null }}.
Taking $W=\{\bullet\}$ proves~\lk{section*.105}{\textup{{\textup  {(ii)}}\null }}.
\end{proof}

\begin{construction}[Interval extensions of endpoint-preserving maps]
\label{con:cells-interval-extension}
Let $u\colon[m]\to[m']$ be an endpoint-preserving map in $\Delta$ ($u(0)=0$ and $u(m)=m'$), and let $a,b\geq0$.
Define the endpoint-preserving map $u_{a,b}\colon[a+m+b]\to[a+m'+b]$ in $\Delta$ by
\[
  u_{a,b}(t)=
  \left\{\begin{equations*}[l'l][t]
    t, & 0\leq t\leq a,\\
    a+u(t-a), & a\leq t\leq a+m,\\
    t+m'-m, & a+m\leq t\leq a+m+b.
  \end{equations*}\right.
\]
\end{construction}

\begin{lemma}[Interval extensions as cobase changes and Segal pullbacks]
\label{lem:cells-interval-extension}
Let $u\colon[m]\to[m']$ be an endpoint-preserving map in $\Delta$ and let $a,b\geq0$, with interval extension $u_{a,b}\colon[a+m+b]\to[a+m'+b]$ (\lk{construction.1.3.7}{Construction\nobreakspace 1.3.7\null }).
\begin{enumerate}[label=\textup{(\roman*)}]
  \item\ilb{item:cells-interval-extension-generators}
    For $u=d^1\colon[1]\to[2]$, $u_{a,b}$ is the inner coface $d^{a+1}\colon[a+1+b]\to[a+2+b]$.
    For $u=s^0\colon[1]\to[0]$, $u_{a,b}$ is the codegeneracy $s^a\colon[a+1+b]\to[a+b]$.
  \item\ilb{item:cells-interval-extension-segal}
    For every Segal space $Z\in\Fun(\Delta^{\op},\Spa)$, the interval restriction equivalences
    \[
      Z_{a+r+b}\xrightarrow{\ \simeq\ }Z_a\mathop{\times}_{Z_0}Z_r\mathop{\times}_{Z_0}Z_b
      \qquad(r\in\{m,m'\})
    \]
    identify $u_{a,b}^*\colon Z_{a+m'+b}\to Z_{a+m+b}$ with $\id_{Z_a}\times_{\id_{Z_0}}u^*\times_{\id_{Z_0}}\id_{Z_b}$.
  \item\ilb{item:cells-interval-extension-cobase}
    In $\Catn{1}$, $u_{a,b}$ is a two-step cobase change of $u$.
\end{enumerate}
\end{lemma}
\begin{proof}[prf:cells-interval-extension]
\emph{Assertion~\lk{section*.109}{\textup{{\textup  {(i)}}\null }}.}
At $u=d^1$ ($m=1$, $m'=2$, $u(0)=0$, $u(1)=2$), the formula of \lk{construction.1.3.7}{Construction\nobreakspace 1.3.7\null } gives $u_{a,b}(t)=t$ for $0\leq t\leq a$ and $u_{a,b}(t)=t+1$ for $a+1\leq t\leq a+1+b$, which is $d^{a+1}$.
At $u=s^0$ ($m=1$, $m'=0$, $u(0)=u(1)=0$), the formula gives $u_{a,b}(t)=t$ for $0\leq t\leq a$ and $u_{a,b}(t)=t-1$ for $a+1\leq t\leq a+1+b$, which is $s^a$.

\emph{Assertion~\lk{section*.110}{\textup{{\textup  {(ii)}}\null }}.}
For $r\geq0$, let $\lambda_a^{(r)}\colon[a]\to[a+r+b]$ ($i\mapsto i$), $\mu_r\colon[r]\to[a+r+b]$ ($i\mapsto a+i$), and $\rho_b^{(r)}\colon[b]\to[a+r+b]$ ($i\mapsto a+r+i$) be the three interval inclusions.
By \lk{construction.1.3.7}{Construction\nobreakspace 1.3.7\null }, $u_{a,b}\circ\lambda_a^{(m)}=\lambda_a^{(m')}$, $u_{a,b}\circ\mu_m=\mu_{m'}\circ u$, and $u_{a,b}\circ\rho_b^{(m)}=\rho_b^{(m')}$, matching the shared endpoints $a$ and $a+m$ with $a$ and $a+m'$.
Evaluating a Segal space $Z$ on these identities yields the identification of $u_{a,b}^*$ with $\id_{Z_a}\times_{\id_{Z_0}}u^*\times_{\id_{Z_0}}\id_{Z_b}$.

\emph{Assertion~\lk{section*.111}{\textup{{\textup  {(iii)}}\null }}.}
Consider the two pasted diagrams in $\Catn{1}$:
\[
  \dg{24}{158.09549pt}{26.67615pt}{27.16907pt}
  \qquad
  \dg{25}{190.83755pt}{27.31714pt}{27.2302pt}
\]
By \lk{section*.51}{Proposition\nobreakspace 1.1.21\null \nobreakspace\textup{{\textup  {(ii)}}\null }}, each left square and each outer rectangle is an ordinal pushout along $[0]$.
When $m'=0$, the left outer rectangle has horizontal identities on $[0]$ and $[a]$.
By pushout cancellation \cite[{Proposition~7.6.2.40, \href{https://kerodon.net/tag/03FZ}{Tag\nobreakspace 03FZ}}]{Lur18}, $u_{a,b}$ is a cobase change of $u_{a,0}$, which is a cobase change of $u$.
\end{proof}

\begin{proposition}[Active and inert maps of simplices]
\label{prop:cells-active-inert-delta}
Regard $\Delta=\Theta_1\hookrightarrow\Catn{1}$ via \lk{section*.50}{Proposition\nobreakspace 1.1.21\null \nobreakspace\textup{{\textup  {(i)}}\null }}.
\begin{enumerate}[label=\textup{(\roman*)}]
  \item\ilb{item:cells-active-inert-delta-ordinal-maps}
    A map $\alpha\colon[m]\to[m']$ in $\Delta$ is active in $\Catn{1}$ if and only if $\alpha(0)=0$ and $\alpha(m)=m'$, and $\alpha$ is inert in $\Catn{1}$ if and only if for every $0\leq i\leq m$, $\alpha(i)=\alpha(0)+i$.
  \item\ilb{item:cells-active-inert-delta-endpoint-factorization}
    Every endpoint-preserving map $\beta\colon[m]\to[p]$ in $\Delta$ factors as a composite of codegeneracies followed by a composite of inner cofaces.
  \item\ilb{item:cells-active-inert-delta-factorization-ordinal-map}
    The support of $\alpha\colon[m]\to[m']$ in $\Catn{1}$ is
    \[
      [m]\xactto[\beta]{[\alpha(m)-\alpha(0)]}\xinertto[\mu]{[m']},
      \qquad \beta(i)=\alpha(i)-\alpha(0),\quad \mu(j)=\alpha(0)+j.
    \]
    In particular, $(\Act,\Inert)$ restricts to the active--inert factorization system on $\Delta$ whose active maps are the endpoint-preserving maps and whose inert maps are the interval inclusions.
\end{enumerate}
\end{proposition}
\begin{proof}[prf:cells-active-inert-delta]
Under $\Delta=\Theta_1\hookrightarrow\Catn{1}$, we have $c_0=[0]$, $c_1=[1]$, $c_1\amalg_{c_0}c_1=[2]$, $\walkingid\colon[1]\to[0]$ is $s^0$, and $\nabla_{0,1}\colon[1]\to[2]$ is $d^1$ ($0\mapsto0$, $1\mapsto2$).
In particular, $s^0,d^1\in S_1\subseteq\Act$ (\lk{section*.83}{Proposition\nobreakspace 1.2.15\null \nobreakspace\textup{{\textup  {(i)}}\null }}).

\emph{Step~1: every inner coface and every codegeneracy is active in $\Catn{1}$.}
By \lk{lemma.1.3.8}{Lemma\nobreakspace 1.3.8\null }\lk{section*.109}{\textup{{\textup  {(i)}}\null }} and~\lk{section*.111}{\textup{{\textup  {(iii)}}\null }}, every inner coface $d^{a+1}\colon[a+1+b]\to[a+2+b]$ is a two-step cobase change of $d^1$, and every codegeneracy $s^a\colon[a+1+b]\to[a+b]$ is a two-step cobase change of $s^0$.
By \lk{section*.83}{Proposition\nobreakspace 1.2.15\null \nobreakspace\textup{{\textup  {(i)}}\null }}, every inner coface and every codegeneracy lies in $\Act$.

\emph{Step~2: every endpoint-preserving map factors into codegeneracies and inner cofaces and is active in $\Catn{1}$.}
Let $\beta\colon[m]\to[p]$ be a map in $\Delta$ satisfying $\beta(0)=0$ and $\beta(m)=p$.
Put $q=\#\im(\beta)-1\geq0$, and factor $\beta=\delta\circ\pi$ uniquely in $\Delta$ as a surjection $\pi\colon[m]\twoheadrightarrow[q]$ followed by an injection $\delta\colon[q]\hookrightarrow[p]$.
If $m>q$, then there exists $0\leq j<m$ with $\pi(j)=\pi(j+1)$, so $\pi$ factors through $s^j\colon[m]\to[m-1]$; induction on $m-q$ expresses $\pi$ as a composite of codegeneracies.
Because $\pi$ is surjective, we have $\delta(0)=\beta(0)=0$ and $\delta(q)=\beta(m)=p$.
If $q<p$, then $k=\max([p]\setminus\im(\delta))$ satisfies $0<k<p$, so $\delta=d^k\circ\delta'$ for an endpoint-preserving injection $\delta'\colon[q]\hookrightarrow[p-1]$; induction on $p-q$ expresses $\delta$ as a composite of inner cofaces.
This proves~\lk{section*.114}{\textup{{\textup  {(ii)}}\null }}.
By Step~1 and \lk{section*.84}{Proposition\nobreakspace 1.2.15\null \nobreakspace\textup{{\textup  {(ii)}}\null }}, $\beta$ is active in $\Catn{1}$.

\emph{Step~3: every interval inclusion is inert in $\Catn{1}$.}
Let $\mu\colon[p]\to[m']$ be given by $\mu(j)=a+j$ ($0\leq a\leq m'-p$).
By full faithfulness of $\Delta\hookrightarrow\Catn{1}$, \lk{equation.1.3}{Equation\nobreakspace 1.3\null } for $\nabla_{0,1}=d^1$ and $\mu$ is the set square on $\Hom_\Delta([2],-)\to\Hom_\Delta([1],-)$.
Given $0\leq j_0\leq j_2\leq p$ and $0\leq k_0\leq k_1\leq k_2\leq m'$ with $a+j_0=k_0$ and $a+j_2=k_2$, we have $0\leq j_0\leq k_1-a\leq j_2\leq p$, so $(j_0\leq k_1-a\leq j_2)$ is the unique lift in $\Hom_\Delta([2],[p])$.
Hence $\mu$ is inert by \lk{proposition.1.2.14}{Proposition\nobreakspace 1.2.14\null }.

\emph{Step~4: active--inert factorizations and characterizations~\lk{section*.113}{\textup{{\textup  {(i)}}\null }} and~\lk{section*.115}{\textup{{\textup  {(iii)}}\null }}.}
Every map $\alpha\colon[m]\to[m']$ in $\Delta$ factors as $\alpha=\mu\circ\beta$, where $\beta\colon[m]\to[\alpha(m)-\alpha(0)]$ is defined by $\beta(i)=\alpha(i)-\alpha(0)$ and $\mu\colon[\alpha(m)-\alpha(0)]\to[m']$ is defined by $\mu(j)=\alpha(0)+j$.
By Step~2, $\beta$ is active in $\Catn{1}$, and by Step~3, $\mu$ is inert in $\Catn{1}$; this proves~\lk{section*.115}{\textup{{\textup  {(iii)}}\null }}.
By uniqueness of active--inert factorizations (\lk{section*.88}{Proposition\nobreakspace 1.2.15\null \nobreakspace\textup{{\textup  {(vi)}}\null }}) and full faithfulness of $\Delta\hookrightarrow\Catn{1}$, $\alpha$ is active if and only if $\mu$ is an isomorphism in $\Delta$, meaning $\alpha(0)=0$ and $\alpha(m)=m'$, and $\alpha$ is inert if and only if $\beta$ is an isomorphism in $\Delta$, meaning that for every $0\leq i\leq m$, $\alpha(i)=\alpha(0)+i$.
This proves~\lk{section*.113}{\textup{{\textup  {(i)}}\null }}.
\end{proof}

\begin{proposition}[Inert functors of $(\infty,1)$-categories are cartesian on endpoint-preserving maps]
\label{prop:cells-inert-culf}
Under $N_1\colon\Catn{1}\hookrightarrow\Fun(\Delta^{\op},\Spa)$ (\lk{convention.1.1.16}{Convention\nobreakspace 1.1.16\null }), a functor $f\colon C\to D$ in $\Catn{1}$ is inert (\lk{definition.1.2.11}{Definition\nobreakspace 1.2.11\null }) if and only if $N_1f$ is cartesian on every endpoint-preserving map of $\Delta$.
\end{proposition}
\begin{proof}[prf:cells-inert-culf]
For every $f\colon C\to D$ in $\Catn{1}$ and every $\alpha\colon[m]\to[m']$ in $\Delta$, the equivalence $(N_1(-))_r\simeq\Map([r],-)$ (\lk{theorem.A.3.6}{Theorem\nobreakspace A.3.6\null }) identifies the naturality square of $N_1f$ at $\alpha$ with the square \lk{equation.1.3}{Equation\nobreakspace 1.3\null } for $a=\alpha$ and $b=f$.
If $f$ is inert, then \lk{equation.1.3}{Equation\nobreakspace 1.3\null } is cartesian for every active morphism (\lk{definition.1.2.13}{Definition\nobreakspace 1.2.13\null }, \lk{lemma.1.2.10}{Lemma\nobreakspace 1.2.10\null }), and in particular for every endpoint-preserving map of $\Delta$ (\lk{section*.113}{Proposition\nobreakspace 1.3.9\null \nobreakspace\textup{{\textup  {(i)}}\null }}).
Conversely, if $N_1f$ is cartesian on every endpoint-preserving map of $\Delta$, then it is cartesian on $S_1=\{s^0,d^1\}$, so $f$ is inert (\lk{definition.1.2.11}{Definition\nobreakspace 1.2.11\null }, \lk{lemma.1.2.10}{Lemma\nobreakspace 1.2.10\null }).
\end{proof}

\begin{example}[Marked supports of $1$-cells]
\label{ex:cells-dimension-one}
For $n=1$, $S_1=\{\walkingid\colon c_1\to c_0,\ \nabla_{0,1}\colon c_1\to c_1\amalg_{c_0}c_1\}$, so a functor $f\colon C\to D$ of $\Catn{1}$ is inert if and only if the following two squares are cartesian:
\begin{enumerate}[label=\textup{(\arabic*)}]
  \item
    \[
      \dg{26}{164.61597pt}{29.86682pt}{29.86685pt}
    \]
  \item
    \[
      \dg{27}{271.90683pt}{35.16757pt}{33.67676pt}
    \]
\end{enumerate}
In words, a $1$-cell $x$ of $C$ is equivalent to an identity if $f(x)$ is, and every decomposition $f(x)\simeq z\circ_0y$ has a contractible space of lifts to decompositions of $x$.
For $m\geq1$, let $P_m=c_1\amalg_{c_0}\cdots\amalg_{c_0}c_1\simeq[m]$ (\lk{section*.51}{Proposition\nobreakspace 1.1.21\null \nobreakspace\textup{{\textup  {(ii)}}\null }}), and set $P_0=c_0=[0]$.
The endpoint-preserving map $a_m\colon c_1\actto P_m$ sending $\sigma_0^-$ and $\sigma_0^+$ to the endpoints of $P_m$ is active by \lk{section*.113}{Proposition\nobreakspace 1.3.9\null \nobreakspace\textup{{\textup  {(i)}}\null }}.
Consequently, whenever a $1$-cell $x\colon c_1\to C$ factors as $x\simeq g\,a_m$ through an inert functor $g\colon P_m\inertto C$, $(P_m,a_m)$ is the marked support of $x$.
\end{example}

\begin{notation}[Embedding into $(\infty,\omega)$-categories]
\label{not:cells-loubaton-embedding}
For every $n\geq0$, fix an equivalence between $\Catn{n}$ and Loubaton's $\infty$-category of $(\infty,n)$-categories that restricts to the identity on $\Theta_n$.
Under this equivalence, let $i_n$ be the fully faithful embedding of $\Catn{n}$ into $(\infty,\omega)$-categories, with left adjoint $\tau_n^{\mathrm i}$ and right adjoint $\tau_n$ \cite[{\S2.2.1}]{Lou24}.
\end{notation}

\begin{proposition}[Inert functors are Loubaton's discrete Conduch\'e functors]
\label{prop:cells-loubaton-comparison}
Let $n\geq0$ and let $i_n$ be as in \lk{notation.1.3.12}{Notation\nobreakspace 1.3.12\null }.
A functor $f$ of $\Catn{n}$ is inert (\lk{definition.1.2.11}{Definition\nobreakspace 1.2.11\null }) if and only if $i_n(f)$ is discrete Conduch\'e in the sense of \cite[{\S2.1.2 and \S2.2.2}]{Lou24}.
\end{proposition}
\begin{proof}[prf:cells-loubaton-comparison]
In \cite[{\S2.1.2 and \S2.2.2}]{Lou24}, a functor of $(\infty,\omega)$-categories is discrete Conduch\'e if it is right orthogonal to the units $c_{k+1}\to c_k$, the walking compositions $\nabla_{i,k}$ ($0\leq i<k$), and $\id_{c_k}$ ($k\geq0$).
By \lk{proposition.1.2.3}{Proposition\nobreakspace 1.2.3\null }, a morphism $s$ of $(\infty,\omega)$-categories satisfies $s\perp i_n(f)$ if and only if $\tau_n^{\mathrm i}(s)\perp f$.
On $\Theta\to\Theta_n$, $\tau_n^{\mathrm i}$ acts by $c_k\mapsto c_{\min(n,k)}$ \cite[{\S2.2.1}]{Lou24}.
Hence $\tau_n^{\mathrm i}$ fixes $S_n$, sends every unit $c_k\to c_{k-1}$ ($k>n$) and every $\nabla_{i,k}$ ($n\leq i<k$) to $\id_{c_n}$, and sends every $\nabla_{i,k}$ ($i<n<k$) to $\nabla_{i,n}\in S_n$.
Thus $i_n(f)$ is discrete Conduch\'e if and only if $s\perp f$ for every $s\in S_n$, that is, $f$ is inert.
\end{proof}

\begin{lemma}[Comparison of truncation adjoints]
\label{lem:cells-loubaton-truncations}
Let $0\leq k\leq n$.
The functors of \lk{notation.1.1.25}{Notation\nobreakspace 1.1.25\null } and \lk{notation.1.3.12}{Notation\nobreakspace 1.3.12\null } satisfy
\[
  i_n\iota_{k,n}\simeq i_k,\qquad
  \tau_{\leq k}\simeq\tau_k^{\mathrm i}i_n,\qquad
  (-)_{\leq k}\simeq\tau_ki_n.
\]
\end{lemma}
\begin{proof}[prf:cells-loubaton-truncations]
Both $i_n\iota_{k,n}$ and $i_k$ restrict on $\Theta_k$ to the embedding of $\Theta_k\subseteq\Theta$ into $(\infty,\omega)$-categories (\lk{section*.55}{Proposition\nobreakspace 1.1.24\null \nobreakspace\textup{{\textup  {(ii)}}\null }}, \cite[{\S2.2.1}]{Lou24}).
Hence for every $T\in\Theta_k$ and every $(\infty,\omega)$-category $Y$, the adjunctions of \lk{section*.54}{Proposition\nobreakspace 1.1.24\null \nobreakspace\textup{{\textup  {(i)}}\null }} and \lk{notation.1.3.12}{Notation\nobreakspace 1.3.12\null } give natural equivalences
\[
  \Map(T,\tau_kY)
  \simeq\Map(i_kT,Y)
  \simeq\Map(i_n\iota_{k,n}T,Y)
  \simeq\Map\bigl(T,(\tau_nY)_{\leq k}\bigr).
\]
Since the restricted nerve $D\mapsto\Map(-,D)|_{\Theta_k^{\op}}$ is fully faithful on $\Catn{k}$ (\lk{proposition.A.3.17}{Proposition\nobreakspace A.3.17\null }), they lift to an equivalence of functors $\tau_k\simeq(\tau_n(-))_{\leq k}$.
Passing to left adjoints gives $i_k\simeq i_n\iota_{k,n}$.

Since $i_n$ is fully faithful, $\tau_ni_n\simeq\id_{\Catn{n}}$, and hence $\tau_ki_n\simeq(\tau_ni_n(-))_{\leq k}\simeq(-)_{\leq k}$.
For $C\in\Catn{n}$ and $D\in\Catn{k}$, full faithfulness of $i_n$ also gives the natural equivalences
\begin{equations*}[rL]
  \Map(\tau_k^{\mathrm i}i_nC,D)
  &\simeq\Map(i_nC,i_kD)
  \simeq\Map(i_nC,i_n\iota_{k,n}D)\\
  &\simeq\Map(C,\iota_{k,n}D)
  \simeq\Map(\tau_{\leq k}C,D).
\end{equations*}
By Yoneda \cite[{Theorem~8.3.3.13, \href{https://kerodon.net/tag/03NJ}{Tag\nobreakspace 03NJ}}]{Lur18}, $\tau_k^{\mathrm i}i_n\simeq\tau_{\leq k}$.
\end{proof}

\begin{remark}[Algebraic morphisms in Loubaton's framework]
\label{rem:cells-loubaton}
A morphism $u$ of $\Theta$ is \emph{algebraic} if in every factorization $u=gv$ with $g$ globular, $g$ is an isomorphism \cite[{\S1.1.2}]{Lou24}.
By \lk{proposition.1.3.13}{Proposition\nobreakspace 1.3.13\null } and \cite[{\S2.2.2}]{Lou24}, a functor $f$ of $\Catn{n}$ is inert if and only if $i_n(f)$ is right orthogonal to all algebraic morphisms of $\Theta$.
Equivalently, $f$ is right orthogonal to all algebraic morphisms of $\Theta_n$.
Indeed, these include the elements of $S_n$, and they remain algebraic in $\Theta$ because every globular morphism of $\Theta$ with target in $\Theta_n$ has its source in $\Theta_n$.
\end{remark}

\begin{remark}[Inert functors in the literature]
\label{rem:cells-inert-literature}
In dimension $n=1$, inert functors are the CULF functors of G\'alvez-Carrillo--Kock--Tonks \cite[{\S4 and Lemma~4.1}]{GCKT18} and Hackney--Kock \cite[{\S3.2}]{HK26} (\lk{proposition.1.3.10}{Proposition\nobreakspace 1.3.10\null }).
In arbitrary dimension, inert functors agree with Loubaton's discrete Conduch\'e functors (\lk{proposition.1.3.13}{Proposition\nobreakspace 1.3.13\null }, \lk{remark.1.3.15}{Remark\nobreakspace 1.3.15\null }).
For strict $\omega$-categories, Guetta proves that every discrete Conduch\'e $\omega$-functor into a free $\omega$-category on a polygraph has a polygraphic source \cite[{Theorem~6.11}]{Gue20}, the strict analogue of the stability of free $(\infty,n)$-categories under inert domains proved in \lk{theorem.2.6.7}{Theorem\nobreakspace 2.6.7\null }.
The active--inert terminology follows that of algebraic patterns \cite[{\S3.1 and Example~3.1.4}]{BHS25}, of which $\Delta^{\op}$ is the basic example (\lk{section*.115}{Proposition\nobreakspace 1.3.9\null \nobreakspace\textup{{\textup  {(iii)}}\null }}).
\end{remark}

\endgroup 
\begingroup 
\nn{}

\chapter{Computads and free \texorpdfstring{$(\infty,n)$}{(infinity,n)}-categories}\label{chap:contexts}

A computad specifies spaces of generators and their attaching spheres one dimension at a time (\lk{definition.2.1.2}{Definition\nobreakspace 2.1.2\null }).
For $n\geq1$, the nerve of an attachment $B[\pi]$ of $n$-cells to an $(\infty,n)$-category $B$ is the ordered directional Segalification of the pointwise pushout of nerves, with no further completion (\lk{theorem.2.3.22}{Theorem\nobreakspace 2.3.22\null }).
For $X\in\Cpd_n$ and $0\leq k\leq n$, the $k$-generators of $X$ are the primitive $k$-cells of $\Free X$ (\lk{proposition.2.5.3}{Proposition\nobreakspace 2.5.3\null }, \lk{corollary.2.4.1}{Corollary\nobreakspace 2.4.1\null }).
Hence the free functor restricts to an equivalence $\Free\colon\Cpd_n\xrightarrow{\simeq}(\Free_n)^{\Inert}$ (\lk{theorem.2.6.2}{Theorem\nobreakspace 2.6.2\null }).
Every inert functor into a free category has free domain (\lk{theorem.2.6.7}{Theorem\nobreakspace 2.6.7\null }).
The right adjoint $U_n$ of $\Free$ (\lk{proposition.2.7.2}{Proposition\nobreakspace 2.7.2\null }) yields the universal free category $\Univ{n}$, which classifies computads by inert functors (\lk{corollary.2.7.6}{Corollary\nobreakspace 2.7.6\null }).
Finally, $\abs{\Free X_{\leq0}}\simeq\Gen_0(X)$, and, for $1\leq k\leq n$, the space $\abs{\Free X_{\leq k}}$ is obtained from $\abs{\Free X_{\leq k-1}}$ by attaching $\Gen_k(X)\times D^k$ along $\Gen_k(X)\times S^{k-1}$ (\lk{proposition.2.10.1}{Proposition\nobreakspace 2.10.1\null }).

The cell calculations in \lk{subsection.1.1.1}{Subsection\nobreakspace 1.1.1\null } and the attachment calculus in \lk{section.2.2}{Section\nobreakspace 2.2\null }, \lk{section.2.3}{Section\nobreakspace 2.3\null }, and \lk{section.2.4}{Section\nobreakspace 2.4\null } use reduced complete $n$-fold Segal spaces.
The comparison proofs use models in \lk{proposition.5.3.7}{Proposition\nobreakspace 5.3.7\null }, \lk{theorem.5.3.28}{Theorem\nobreakspace 5.3.28\null }, \lk{construction.7.1.33}{Construction\nobreakspace 7.1.33\null }, and \lk{proposition.7.1.32}{Proposition\nobreakspace 7.1.32\null }.
The suspension nerve computation is in \lk{construction.4.1.1}{Construction\nobreakspace 4.1.1\null } and \lk{lemma.4.1.2}{Lemma\nobreakspace 4.1.2\null }.
Pasting computads use the model in the globe test (\lk{lemma.6.1.4}{Lemma\nobreakspace 6.1.4\null }), the lower-row calculation (\lk{lemma.6.2.8}{Lemma\nobreakspace 6.2.8\null }), and the layer decomposition (\lk{theorem.6.2.11}{Theorem\nobreakspace 6.2.11\null }).
The attachment formulas of \lk{theorem.2.4.13}{Theorem\nobreakspace 2.4.13\null } supply the lower-row and linearization arguments.
The directed-interval proof \lk{section*.628}{Proof of\space Lemma\nobreakspace 6.6.4\null } uses the outer Segal nerve.
The occurrence arguments use direction-one completeness in \lk{lemma.7.3.3}{Lemma\nobreakspace 7.3.3\null } and the outer Segal nerve in the equal-endpoint case of \lk{section*.766}{Proof of\space Proposition\nobreakspace 7.3.11\null }.
The active-necklace arguments use models in \lk{section.8.5}{Section\nobreakspace 8.5\null }, \lk{lemma.8.8.1}{Lemma\nobreakspace 8.8.1\null }, the strict comparison in \lk{section*.938}{Proof of\space Lemma\nobreakspace 8.6.2\null }, and \lk{proposition.8.9.6}{Proposition\nobreakspace 8.9.6\null }.

This chapter relies on \lk{section.A.3}{Section\nobreakspace A.3\null }, \lk{section.A.5}{Section\nobreakspace A.5\null }, \lk{section.A.7}{Section\nobreakspace A.7\null }, and \lk{section.A.10}{Section\nobreakspace A.10\null } of the literature appendix.

The same model inventory appears in \lk{section.A.14}{Section\nobreakspace A.14\null }.

\section{Computads and free categories}\label{sec:cpd-def}

\begin{definition}[Cell attachments]
\label{def:cpd-cell-attachment}
Let $n\geq0$, let $0\leq j\leq n$, let $B\in\Catn{n}$, let $E\in\Spa$, and let $\pi\colon E\to\Map(\partial c_j,B)$ be a map of spaces.
The \emph{cell attachment} of an $E$-indexed family of $j$-cells to $B$ along $\pi$ is the pushout $B[\pi]=B\amalg_{E\times\partial c_j}(E\times c_j)$ in $\Catn{n}$,
\[
  \dg{28}{108.75922pt}{28.97607pt}{28.97607pt}
\]
where the top arrow is adjoint to $\pi$ (\lk{lemma.1.1.9}{Lemma\nobreakspace 1.1.9\null }, \lk{notation.1.1.26}{Notation\nobreakspace 1.1.26\null }).
Write $\mathrm{in}_B\colon B\to B[\pi]$ for the right vertical leg of the pushout and $\gamma_\pi\colon E\to\Map(c_j,B[\pi])$ for the map adjoint to the bottom leg $E\times c_j\to B[\pi]$.
\end{definition}

\begin{definition}[Computads and free categories]
\label{def:pasting-free-context}
Define the $\infty$-category $\Cpd_n$ of \emph{$n$-computads} and the \emph{free functor} $\Free\colon\Cpd_n\to\Catn{n}$ recursively on $n\geq0$, starting with $\Cpd_0=\Spa$ and $\Free=\id_{\Spa}$.
For $n\geq1$, given $\Cpd_{n-1}$ and $\Free\colon\Cpd_{n-1}\to\Catn{n-1}$, define $\Cpd_n$ by the pullback square
\[
  \dg{29}{169.38669pt}{28.87807pt}{31.58522pt}
\]
Thus an \emph{$n$-computad} is a triple $X=(X_{\leq n-1},\Gen_n(X),\partial_n)$ with $X_{\leq n-1}\in\Cpd_{n-1}$, $\Gen_n(X)\in\Spa$, and $\partial_n\colon\Gen_n(X)\to\Map(\partial c_n,\Free X_{\leq n-1})$.
Its \emph{free category} is $\Free X=(\Free X_{\leq n-1})[\partial_n]$ in $\Catn{n}$ (\lk{definition.2.1.1}{Definition\nobreakspace 2.1.1\null }), where $\Free X_{\leq n-1}\in\Catn{n-1}\hookrightarrow\Catn{n}$ (\lk{lemma.1.1.29}{Lemma\nobreakspace 1.1.29\null }); this pushout defines $\Free\colon\Cpd_n\to\Catn{n}$.
\end{definition}

The strict precedents are the computads of Street, Batanin, and Makkai (cf.\ \cite{MZ08} and \cite{Gue20}). Here generators form spaces, and the attachment construction allows an arbitrary $(\infty,n)$-category as base.

\begin{lemma}[Mapping spaces of computads]
\label{lem:cpd-mapping-spaces}
For $n\geq1$ and $X=(X_{\leq n-1},\Gen_n(X),\partial_n)$, $Y=(Y_{\leq n-1},\Gen_n(Y),\partial_n')$ in $\Cpd_n$ (\lk{definition.2.1.2}{Definition\nobreakspace 2.1.2\null }), there is a natural equivalence
\begin{equation}\label{eq:cpd-maps}
  \begin{equations*}[rL]
    \Map_{\Cpd_n}(X,Y)\simeq{}
    &\Map_{\Cpd_{n-1}}(X_{\leq n-1},Y_{\leq n-1})\\
    &\qquad\mathop{\times}_{\Map(\Gen_n(X),\Map(\partial c_n,\Free Y_{\leq n-1}))}
    \Map\bigl(\Gen_n(X),\Gen_n(Y)\bigr),
  \end{equations*}
\end{equation}
where the maps to the base are $g\mapsto\Map(\partial c_n,\Free g)\circ\partial_n$ and $u\mapsto\partial_n'\circ u$.
\end{lemma}
\begin{proof}[prf:cpd-mapping-spaces]
By \lk{definition.2.1.2}{Definition\nobreakspace 2.1.2\null }, $\Cpd_n$ is the pullback of $\ev_1\colon\Fun([1],\Spa)\to\Spa$ along $\Map(\partial c_n,\Free(-))\colon\Cpd_{n-1}\to\Spa$.
Evaluating mapping spaces in a pullback of $\infty$-categories and using the formula for mapping spaces in $\Fun([1],\Spa)$ yields \lk{equation.2.1}{Equation\nobreakspace 2.1\null } with the stated maps to the base.
\end{proof}

\begin{notation}[Truncations and generators]
\label{not:cpd-generators}
Let $n\geq0$ and $X\in\Cpd_n$.
Iterating $X\mapsto X_{\leq n-1}$ (\lk{definition.2.1.2}{Definition\nobreakspace 2.1.2\null }) defines the \emph{$k$-truncation} $X_{\leq k}\in\Cpd_k$ and the space $\Gen_k(X)\in\Spa$ of \emph{$k$-generators} ($0\leq k\leq n$), with $\Gen_0(X)=X_{\leq0}$, $X_{<k}=X_{\leq k-1}$ ($1\leq k\leq n$), and $X_{\leq-1}=\varnothing$.
Extension by empty higher generator spaces defines functors $\mathrm{incl}\colon\Cpd_k\to\Cpd_n$ ($0\leq k\leq n$).
\end{notation}

\begin{definition}[Free categories]
\label{def:cpd-free-categories}
Write $\Free_n\hookrightarrow\Catn{n}$ for the full subcategory spanned by the essential image of $\Free\colon\Cpd_n\to\Catn{n}$ (\lk{definition.2.1.2}{Definition\nobreakspace 2.1.2\null }); its objects are called \emph{free categories}.
\end{definition}

\begin{construction}[Coskeleton functors on computads]
\label{con:cpd-coskeleton}
For every $r\geq0$ and every $C\in\Cpd_r$, define $\cosk_{r,r+1}\colon\Cpd_r\to\Cpd_{r+1}$ by
\[
  \cosk_{r,r+1}(C)=\bigl(C,\,\Map(\partial c_{r+1},\Free C),\,\id\bigr)\in\Cpd_{r+1}.
\]
For $0\leq k\leq n$, define $\cosk_k\colon\Cpd_k\to\Cpd_n$ as the composite $\cosk_{n-1,n}\circ\cdots\circ\cosk_{k,k+1}$, with $\cosk_n=\id_{\Cpd_n}$.
\end{construction}

\begin{lemma}[Colimits and truncation adjunctions]
\label{lem:cpd-colimits}
Let $n\geq0$.
The $\infty$-category $\Cpd_n$ has small colimits, every functor $\Gen_k\colon\Cpd_n\to\Spa$ ($0\leq k\leq n$) preserves small colimits, and $\Free\colon\Cpd_n\to\Catn{n}$ preserves small colimits.
For $0\leq k\leq n$, the extension functor $\mathrm{incl}\colon\Cpd_k\to\Cpd_n$ (\lk{notation.2.1.4}{Notation\nobreakspace 2.1.4\null }) is fully faithful, satisfies $\Free\circ\mathrm{incl}\simeq\iota\circ\Free$ as functors $\Cpd_k\to\Catn{n}$, and fits into adjunctions
\[
  \dg{30}{117.25409pt}{21.61128pt}{17.54744pt}
  \qquad
  \mathrm{incl}\dashv(-)_{\leq k}\dashv\cosk_k,
\]
where $\cosk_k$ is the functor of \lk{construction.2.1.6}{Construction\nobreakspace 2.1.6\null }.
\end{lemma}
\begin{proof}[prf:cpd-colimits]
\emph{Step~1: colimits.}
Induct on $n$, starting with $\Cpd_0=\Spa$.
For $n\geq1$ and a small diagram $X_\lambda=(C_\lambda,E_\lambda,\alpha_\lambda)$ in $\Cpd_n$, put $C=\colim_\lambda C_\lambda\in\Cpd_{n-1}$ and $E=\colim_\lambda E_\lambda\in\Spa$.
Let $\alpha\colon E\to\Map(\partial c_n,\Free C)$ be the map induced on the colimit $E$ by the composites $E_\lambda\xrightarrow{\alpha_\lambda}\Map(\partial c_n,\Free C_\lambda)\to\Map(\partial c_n,\Free C)$ along the colimit legs $j_\lambda\colon C_\lambda\to C$.
For every $Y=(Y_{\leq n-1},\Gen_n(Y),\partial_n')\in\Cpd_n$, we have natural equivalences
\begin{equations*}[rL]
  \Map_{\Cpd_{n-1}}(C,Y_{\leq n-1}) &\simeq\lim_\lambda\Map_{\Cpd_{n-1}}(C_\lambda,Y_{\leq n-1}),\\
  \Map_{\Spa}\bigl(E,\Gen_n(Y)\bigr) &\simeq\lim_\lambda\Map_{\Spa}\bigl(E_\lambda,\Gen_n(Y)\bigr),\\
  \Map_{\Spa}\bigl(E,\Map(\partial c_n,\Free Y_{\leq n-1})\bigr) &\simeq\lim_\lambda\Map_{\Spa}\bigl(E_\lambda,\Map(\partial c_n,\Free Y_{\leq n-1})\bigr).
\end{equations*}
Under these equivalences, for $g\colon C\to Y_{\leq n-1}$ with components $g_\lambda=g\circ j_\lambda$, functoriality of $\Free$ gives $\Map(\partial c_n,\Free g)\circ\alpha|_{E_\lambda}\simeq\Map(\partial c_n,\Free g_\lambda)\circ\alpha_\lambda$, and $u\mapsto\partial_n'\circ u$ acts termwise on the limit.
Because limits commute with fibre products \cite[{dual of Variant~7.3.8.5, \href{https://kerodon.net/tag/06AZ}{Tag\nobreakspace 06AZ}}]{Lur18}, \lk{lemma.2.1.3}{Lemma\nobreakspace 2.1.3\null } (\lk{equation.2.1}{Equation\nobreakspace 2.1\null }) gives
\[
  \Map_{\Cpd_n}\bigl((C,E,\alpha),Y\bigr)\simeq\lim_\lambda\Map_{\Cpd_n}(X_\lambda,Y),
\]
so $(C,E,\alpha)\simeq\colim_\lambda X_\lambda$.
Hence $(-)_{\leq n-1}$ and every $\Gen_k$ preserve small colimits.
The defining pushout of $\Free$ commutes with small colimits because $\Free$ on $\Cpd_{n-1}$ does by induction, $\Catn{n-1}\hookrightarrow\Catn{n}$ does (\lk{section*.70}{Lemma\nobreakspace 1.1.29\null \nobreakspace\textup{{\textup  {(i)}}\null }}), and $(-)\times A$ is a left adjoint (\lk{lemma.1.1.9}{Lemma\nobreakspace 1.1.9\null }, \cite[{Corollary~7.1.4.28, \href{https://kerodon.net/tag/02KE}{Tag\nobreakspace 02KE}}]{Lur18}).

\emph{Step~2: truncation adjoints, full faithfulness, and compatibility with $\Free$.}
For $n\geq1$, $C\in\Cpd_{n-1}$, and $X\in\Cpd_n$, \lk{lemma.2.1.3}{Lemma\nobreakspace 2.1.3\null } (\lk{equation.2.1}{Equation\nobreakspace 2.1\null }) gives natural equivalences
\begin{equations*}[c]
  \Map_{\Cpd_n}\bigl((C,\varnothing,\varnothing),X\bigr)\simeq\Map_{\Cpd_{n-1}}(C,X_{\leq n-1}),\\
  \Map_{\Cpd_n}\Bigl(X,\bigl(C,\Map(\partial c_n,\Free C),\id\bigr)\Bigr)\simeq\Map_{\Cpd_{n-1}}(X_{\leq n-1},C).
\end{equations*}
Hence $\mathrm{incl}\dashv(-)_{\leq n-1}\dashv\cosk_{n-1,n}$.
Composing these adjunctions gives $\mathrm{incl}\dashv(-)_{\leq k}\dashv\cosk_k$ for all $0\leq k\leq n$.
Because the unit $C\to(\mathrm{incl}\,C)_{\leq k}$ is the identity, $\mathrm{incl}$ is fully faithful.
Since attaching an empty family of $j$-cells leaves a category unchanged ($\varnothing\times\partial c_j\simeq\varnothing\simeq\varnothing\times c_j$), induction on $n-k$ gives $\Free\circ\mathrm{incl}\simeq\iota\circ\Free$.
\end{proof}

\begin{definition}[Generator maps and dimension of computads]
\label{def:cpd-generator-maps}
For $0\leq k\leq n$, we identify $\Cpd_k$ with its essential image under the fully faithful functor $\mathrm{incl}\colon\Cpd_k\hookrightarrow\Cpd_n$ (\lk{lemma.2.1.7}{Lemma\nobreakspace 2.1.7\null }) and say that $X\in\Cpd_n$ has \emph{dimension at most $k$} when $X\in\Cpd_k$.
For $X\in\Cpd_n$, the \emph{top generator map} $\gamma_X\colon\Gen_n(X)\to\Map(c_n,\Free X)$ is $\id_X$ under $\Map(c_0,X)\simeq X$ (\lk{section*.61}{Proposition\nobreakspace 1.1.28\null \nobreakspace\textup{{\textup  {(ii)}}\null }}) for $n=0$, and is $\gamma_{\partial_n}\colon\Gen_n(X)\to\Map(c_n,\Free X)$ (\lk{definition.2.1.1}{Definition\nobreakspace 2.1.1\null }, \lk{definition.2.1.2}{Definition\nobreakspace 2.1.2\null }) for $n\geq1$.
For $0\leq k\leq n$, the \emph{$k$-generator map} $\gamma_{X,k}\colon\Gen_k(X)\to\Map(c_k,\Free X)$ is the composite of $\gamma_{X_{\leq k}}$ with $\Map(c_k,\Free(X_{\leq k}\to X))$, where $X_{\leq k}\to X$ is the counit of $\mathrm{incl}\dashv(-)_{\leq k}$ (\lk{lemma.2.1.7}{Lemma\nobreakspace 2.1.7\null }); it is natural in $X$ and is written $\gamma$ when $X$ and $k$ are understood.
\end{definition}

\begin{lemma}[Globe and boundary computads]
\label{lem:cpd-globes}
Let $n\geq0$.
The globes $c_k$ for $0\leq k\leq n$ and the boundaries $\partial c_k$ for $0\leq k\leq n+1$ belong to $\Free_n$ (\lk{definition.2.1.5}{Definition\nobreakspace 2.1.5\null }).
The boundary inclusions $\partial c_k\to c_k$ ($0\leq k\leq n$), the hemisphere inclusions $\sigma_{k-1}^\pm\colon c_{k-1}\to\partial c_k$ ($1\leq k\leq n+1$), and all signed face maps $\sigma_i^\epsilon\colon c_i\to c_k$ ($0\leq i<k\leq n$) are images under $\Free$ of morphisms in $\Cpd_n$.
\end{lemma}
\begin{proof}[prf:cpd-globes]
We construct by induction on $k\geq0$ morphisms $D_k\to G_k$ in $\Cpd_k$, with $D_k\in\Cpd_{\max(k-1,0)}$, together with equivalences $\alpha_k\colon\partial c_k\xrightarrow{\simeq}\Free D_k$ and $\Free G_k\simeq c_k$ under which $\Free(D_k\to G_k)$ identifies with the boundary inclusion $\partial c_k\to c_k$.
For $k=0$, take $D_0=\varnothing\to\ast=G_0$ in $\Cpd_0=\Spa$.
For $k\geq1$, put $D_k=G_{k-1}\amalg_{D_{k-1}}G_{k-1}$ in $\Cpd_{k-1}$ (\lk{lemma.2.1.7}{Lemma\nobreakspace 2.1.7\null }).
Since $\Free$ preserves pushouts (\lk{lemma.2.1.7}{Lemma\nobreakspace 2.1.7\null }), we obtain an equivalence $\alpha_k\colon\partial c_k\simeq c_{k-1}\amalg_{\partial c_{k-1}}c_{k-1}\xrightarrow{\simeq}\Free D_k$ (\lk{section*.57}{Lemma\nobreakspace 1.1.27\null \nobreakspace\textup{{\textup  {(i)}}\null }}) under which the images of the two pushout legs $G_{k-1}\to D_k$ identify with $\sigma_{k-1}^-$ and $\sigma_{k-1}^+$.
Put $G_k=(D_k,\ast,\alpha_k)\in\Cpd_k$; then $\Free G_k=(\Free D_k)[\alpha_k]\simeq c_k$ (\lk{definition.2.1.2}{Definition\nobreakspace 2.1.2\null }), and $\Free(D_k\to G_k)$ identifies with the boundary inclusion $\partial c_k\to c_k$.
Every signed face $\sigma_i^\epsilon$ is a composite of hemisphere inclusions and boundary inclusions (\lk{section*.63}{Proposition\nobreakspace 1.1.28\null \nobreakspace\textup{{\textup  {(iii)}}\null }\nobreakspace\textup{{\textup  {(a)}}\null }}), hence is an image under $\Free$ of a computad map.
Applying $\mathrm{incl}$ (\lk{lemma.2.1.7}{Lemma\nobreakspace 2.1.7\null }) places all of these computads and morphisms in $\Cpd_n$.
\end{proof}

\section{Necklaces and Segalification}\label{sec:cpd-attachments}

The attachment calculus uses the reduced complete $n$-fold Segal model of \lk{subsection.1.1.1}{Subsection\nobreakspace 1.1.1\null }.
It comprises this section, \lk{section.2.3}{Section\nobreakspace 2.3\null }, and \lk{section.2.4}{Section\nobreakspace 2.4\null }.
Its intrinsic consequences include inertness and truncation for attachments of top cells (\lk{theorem.2.3.25}{Theorem\nobreakspace 2.3.25\null }, \lk{corollary.2.3.24}{Corollary\nobreakspace 2.3.24\null }), additive degrees over a lower-dimensional base (\lk{lemma.2.4.14}{Lemma\nobreakspace 2.4.14\null }, \lk{lemma.2.5.1}{Lemma\nobreakspace 2.5.1\null }), and generation by old cells and new generators (\lk{proposition.2.3.26}{Proposition\nobreakspace 2.3.26\null }).
They also include the recovery of the generators of a free category as its primitive cells (\lk{corollary.2.4.22}{Corollary\nobreakspace 2.4.22\null }, \lk{proposition.2.5.3}{Proposition\nobreakspace 2.5.3\null }).
The attachment nerve is computed in \lk{theorem.2.3.22}{Theorem\nobreakspace 2.3.22\null }.
\lk{theorem.2.4.13}{Theorem\nobreakspace 2.4.13\null } exports the last row for use in later chapters.

Inertness in the reduced complete Segal model is detected rowwise by cartesianness on necklaces (\lk{lemma.2.2.8}{Lemma\nobreakspace 2.2.8\null }), and directional Segalification preserves necklace-cartesian maps and commutes with base change along them (\lk{lemma.2.2.9}{Lemma\nobreakspace 2.2.9\null }).

\begin{notation}[Directional Segalification and the walking isomorphism]
\label{not:cpd-segal-nerve}
Let $J$ be the walking isomorphism, the contractible groupoid with two objects (denoted $E$ in \cite[{Example~2.5}]{BSP21}).
Let $\mathrm{N}J\in\Fun(\Delta^{\op},\Spa)$ be its discrete strict nerve, $(\mathrm{N}J)_m=\Hom_{\mathrm{Cat}}([m],J)$; since $J$ is not gaunt, $\mathrm{N}J$ differs from $N_1J$.
Write $\Lseg$ for Segalification of simplicial spaces, $\Lseg_i$ for Segalification in direction $i$ of $n$-fold simplicial spaces, and $\Lseg_n\cdots\Lseg_1$ for the ordered composite.
\end{notation}

\begin{definition}[Necklaces and spines]
\label{def:cpd-necklaces}
A \emph{necklace} is a finite concatenation $T=\Delta^{a_1}\vee\cdots\vee\Delta^{a_s}$ ($s\geq1$, $a_r\geq0$) identifying the terminal vertex of each bead with the initial vertex of the next.
Let $\Nec$ be the category of necklaces and simplicial maps preserving initial and terminal vertices \cite[{\S1.2, Definition~1.10}]{BS25}.
For $b\geq1$, the \emph{$b$-spine} is the necklace $I[b]=\Delta^1\vee\cdots\vee\Delta^1$ ($b$ beads), with $I[0]=\Delta^0$, equipped with the spine inclusion $I[b]\to\Delta^b$.
For a simplicial space $X\in\Fun(\Delta^{\op},\Spa)$ and a necklace $T\in\Nec$, write $X(T)=\Map(T,X)$.
\end{definition}

\begin{definition}[Necklace-cartesian maps]
\label{def:cpd-necklace-cartesian}
A map $f\colon X\to Y$ of simplicial spaces is \emph{cartesian on necklaces} if every morphism $u\colon T\to T'$ in $\Nec$ (\lk{definition.2.2.2}{Definition\nobreakspace 2.2.2\null }) induces a cartesian square
\[
  \dg{31}{102.57993pt}{29.86682pt}{30.07248pt}
\]
A map of $n$-fold simplicial spaces is \emph{cartesian on necklaces} if every coordinate row (with remaining indices fixed) is.
\end{definition}

\begin{proposition}[{One-dimensional necklace formula, \cite[{Theorem~A, Definition~1.14, Lemma~1.15, Observation~1.16, and Proposition~1.17}]{BS25}}]
\label{src:cpd-bs25-necklaces}
For every simplicial space $X\in\Fun(\Delta^{\op},\Spa)$, its Segalification $\Lseg X$ (\lk{notation.2.2.1}{Notation\nobreakspace 2.2.1\null }) satisfies $(\Lseg X)_0\simeq X_0$ and, for every $m\geq1$,
\[
  (\Lseg X)_m\simeq\colim_{(T_1,\ldots,T_m)\in(\Nec^{\op})^m}X(T_1\vee\cdots\vee T_m)
\]
(\lk{definition.2.2.2}{Definition\nobreakspace 2.2.2\null }).
In particular, $(\Lseg X)_1\simeq\colim_{T\in\Nec^{\op}}X(T)$.
Under these equivalences, for $m\geq1$ the long-edge map $\lambda_m^*\colon(\Lseg X)_m\to(\Lseg X)_1$ along $\lambda_m\colon[1]\to[m]$ ($0\mapsto0$, $1\mapsto m$) is induced on colimits by concatenation $\vee\colon(\Nec^{\op})^m\to\Nec^{\op}$, and for $m=0$ the degeneracy $s_0\colon(\Lseg X)_0\to(\Lseg X)_1$ is the colimit leg at $\Delta^0\in\Nec^{\op}$.
For every $m\geq0$, the composite $X_m\to(\Lseg X)_m\to(\Lseg X)_1$ of the Segalification unit with $\lambda_m^*$ (or $s_0$ for $m=0$) is the colimit leg at $\Delta^m\in\Nec^{\op}$.
\end{proposition}
\begin{proof}[prf:cpd-bs25-necklaces]
Let $\cN\hookrightarrow\PSh(\Delta)$ be the essential image of the faithful inclusion $\Nec\to\PSh(\Delta)$ \cite[{Definition~1.11}]{BS25}, equipped with the left adjoint $\ell=\Lseg|_{\cN}\colon\cN\to\Delta$ exhibiting $(\Delta,\Lseg,\cN)$ as a presentation context \cite[{Lemma~1.12}]{BS25}.
By \lk{proposition.A.5.2}{Proposition\nobreakspace A.5.2\null } and \cite[{Theorem~A, Definition~1.14, Lemma~1.15, Observation~1.16, and Proposition~1.17}]{BS25}, $(\Lseg X)_m$ is computed as the colimit over $(\cN\times_{\Delta}\Delta_{[m]/})^{\op}$ and reduces along the final opposite $J_m^{\op}\colon(\Nec^{\op})^m\hookrightarrow(\cN\times_{\Delta}\Delta_{[m]/})^{\op}$ of the initial functor
\[
  J_m\colon\Nec^m\hookrightarrow\cN\mathop{\times}_{\Delta}\Delta_{[m]/},
  \qquad
  (T_1,\ldots,T_m)\longmapsto\Bigl(T_1\vee\cdots\vee T_m,\;[m]\xrightarrow{\Lseg(j_{T_1}\vee\cdots\vee j_{T_m})}\Lseg(T_1\vee\cdots\vee T_m)\Bigr)
\]
(with $J_0(\ast)=(\Delta^0,\id_{[0]})$ and $j_T\colon\Delta^1\to\Lseg(T)$ the unique extrema-preserving map).
For $m\geq1$, precomposing the structure map of $J_m(T_1,\ldots,T_m)$ with $\lambda_m\colon[1]\to[m]$ preserves extrema and therefore equals the unique extrema-preserving map $j_{T_1\vee\cdots\vee T_m}$.
Hence $\lambda_m^*\circ J_m=J_1\circ\vee\colon\Nec^m\to\cN\times_{\Delta}\Delta_{[1]/}$, so $\lambda_m^*\colon(\Lseg X)_m\to(\Lseg X)_1$ is induced on colimits by $\vee\colon(\Nec^{\op})^m\to\Nec^{\op}$.
For $m=0$, precomposing $\id_{[0]}$ with $s^0\colon[1]\to[0]$ gives $j_{\Delta^0}$, so $(s^0)^*(J_0(\ast))=J_1(\Delta^0)$, identifying $s_0$ with the colimit leg at $\Delta^0$.
Finally, the Segalification unit $X_m\to(\Lseg X)_m$ is the colimit leg at $(\Delta^m,\id_{[m]})$ \cite[{Lemma~1.4 and Remark~1.6}]{BS25}, and precomposing $\id_{[m]}$ with $\lambda_m$ (or $s^0$ for $m=0$) yields $(\Delta^m,j_{\Delta^m})=J_1(\Delta^m)$, identifying the composite with the leg at $\Delta^m\in\Nec^{\op}$.
\end{proof}

\begin{lemma}[Categorical equivalences bijective on vertices are Segalification equivalences]
\label{lem:cpd-segalification-categorical-equivalence}
Let $f\colon A\to B$ be a categorical equivalence of simplicial sets that is bijective on $0$-simplices.
Regard $A$ and $B$ as discrete simplicial spaces in $\Fun(\Delta^{\op},\Spa)$.
Then $\Lseg f\colon\Lseg A\to\Lseg B$ is an equivalence.
\end{lemma}
\begin{proof}[prf:cpd-segalification-categorical-equivalence]
Every simplicial set is cofibrant in the Joyal model structure, since its cofibrations are the monomorphisms.
Discrete extension $p_1^*$ is a left Quillen equivalence from the Joyal model structure to the complete Segal space model structure \cite[{Theorem~4.11}]{JT07}.
Thus $p_1^*(f)\colon A\to B$ is a weak equivalence in the complete Segal space model structure \cite[{Theorem~7.2}]{Rez00}.
The Segalification units $A\to\Lseg A$ and $B\to\Lseg B$ are Segal-local equivalences in $\Fun(\Delta^{\op},\Spa)$.
Every complete Segal space is Segal-local, so both units are weak equivalences in the complete Segal space model structure.
By $2$-out-of-$3$, $\Lseg f\colon\Lseg A\to\Lseg B$ is a complete Segal space weak equivalence between Segal spaces.

By \lk{proposition.A.3.13}{Proposition\nobreakspace A.3.13\null }, $\Lseg f$ is a Dwyer--Kan equivalence, so for every pair $(x,y)\in(\Lseg A)_0\times(\Lseg A)_0$ the induced map on derived endpoint fibres
\[
  \fib_{(x,y)}\bigl((\Lseg A)_1\to(\Lseg A)_0\times(\Lseg A)_0\bigr)
  \xrightarrow{\ \simeq\ }
  \fib_{((\Lseg f)_0(x),(\Lseg f)_0(y))}\bigl((\Lseg B)_1\to(\Lseg B)_0\times(\Lseg B)_0\bigr)
\]
is an equivalence.
Since $f$ is bijective on $0$-simplices, $(\Lseg f)_0\simeq f_0\colon A_0\to B_0$ is an equivalence (\lk{proposition.2.2.4}{Proposition\nobreakspace 2.2.4\null }).
Therefore $(\Lseg f)_1$ is a map over the equivalence $A_0\times A_0\xrightarrow{\simeq}B_0\times B_0$ inducing equivalences on all fibres, hence an equivalence \cite[{Corollary~5.1.6.4, \href{https://kerodon.net/tag/01VE}{Tag\nobreakspace 01VE}}]{Lur18}.
The Segal condition on $\Lseg A$ and $\Lseg B$ then yields equivalences $(\Lseg f)_m$ for all $m\geq2$, so $\Lseg f$ is an equivalence in $\Fun(\Delta^{\op},\Spa)$.
\end{proof}

\begin{lemma}[Endpoint-preserving maps and spines detect necklace-cartesian maps]
\label{lem:cpd-necklace-tests}
A map $f\colon X\to Y$ of simplicial spaces is cartesian on necklaces (\lk{definition.2.2.3}{Definition\nobreakspace 2.2.3\null }) if and only if its naturality squares are cartesian for every endpoint-preserving map $[a]\to[b]$ in $\Delta$ and every spine inclusion $I[b]\to\Delta^b$ (\lk{definition.2.2.2}{Definition\nobreakspace 2.2.2\null }).
\end{lemma}
\begin{proof}[prf:cpd-necklace-tests]
Necessity holds since endpoint-preserving ordinal maps and spine inclusions lie in $\Nec$.
Conversely, assume that $f$ is cartesian on every endpoint-preserving ordinal map and every spine inclusion.

\emph{Step~1: for every $T\in\Nec$, the square of $f$ on $T\to\Delta^{v(T)}$ is cartesian.}
For $T=\Delta^{a_1}\vee\cdots\vee\Delta^{a_s}\in\Nec$, put $v(T)=a_1+\cdots+a_s$.
Then $T$ fits into $I[v(T)]\to T\to\Delta^{v(T)}$ in $\Nec$, giving the commutative diagram
\[
  \dg{32}{189.48047pt}{27.69829pt}{27.69829pt}
\]
Here the right square is a limit of beadwise spine squares and the outer rectangle is the spine square for $I[v(T)]\to\Delta^{v(T)}$, so both are cartesian \cite[{dual of Variant~7.3.8.5, \href{https://kerodon.net/tag/06AZ}{Tag\nobreakspace 06AZ}}]{Lur18}.
By pullback cancellation \cite[{Proposition~7.6.2.40, \href{https://kerodon.net/tag/03FZ}{Tag\nobreakspace 03FZ}}]{Lur18}, the left square for $T\to\Delta^{v(T)}$ is cartesian.

\emph{Step~2: every $u\colon T\to T'$ in $\Nec$ decomposes as $u_1\vee\cdots\vee u_t$ with $u_q\colon T_q\to\Delta^{b_q}$.}
Write $T'=\Delta^{b_1}\vee\cdots\vee\Delta^{b_t}$ with $t=1,b_1=0$ if $T'=\Delta^0$, and $b_q\geq1$ for all $q$ otherwise.
Because every bead of $T$ maps into a single bead of $T'$ and $u$ preserves endpoints, splitting $T$ at the first joint vertex mapping to each interior joint vertex of $T'$ decomposes $T=T_1\vee\cdots\vee T_t$ and $u=u_1\vee\cdots\vee u_t$ with $u_q\colon T_q\to\Delta^{b_q}$ in $\Nec$.

\emph{Step~3: conclusion.}
For each $1\leq q\leq t$, the map $u_q$ factors as $T_q\to\Delta^{v(T_q)}\to\Delta^{b_q}$ in $\Nec$.
The square of $f$ on the first factor is cartesian by Step~1, and the square on the second factor is cartesian by hypothesis on endpoint-preserving ordinal maps, so pullback pasting \cite[{Proposition~7.6.2.40, \href{https://kerodon.net/tag/03FZ}{Tag\nobreakspace 03FZ}}]{Lur18} makes the square for $u_q$ cartesian.
Taking the iterated fibre product over $X_0\to Y_0$ shows that the square for $u$ is cartesian \cite[{dual of Variant~7.3.8.5, \href{https://kerodon.net/tag/06AZ}{Tag\nobreakspace 06AZ}}]{Lur18}.
\end{proof}

\needspace{6\baselineskip}
\begin{lemma}[Cartesian maps of Segal spaces]
\label{lem:cpd-culf-segal}
Let $f\colon X\to Y$ be a morphism of Segal spaces in $\Fun(\Delta^{\op},\Spa)$ (\lk{definition.1.1.13}{Definition\nobreakspace 1.1.13\null }).
The following conditions are equivalent:
\begin{enumerate}[label=\textup{(\roman*)}]
  \item\ilb{item:cpd-culf-segal-d1}
    the naturality square of $f$ on $d^1\colon[1]\to[2]$ is cartesian;
  \item\ilb{item:cpd-culf-segal-active}
    for every endpoint-preserving map $\beta\colon[m]\to[p]$ in $\Delta$, the naturality square of $f$ on $\beta$ is cartesian;
  \item\ilb{item:cpd-culf-segal-necklaces}
    the map $f$ is cartesian on necklaces (\lk{definition.2.2.3}{Definition\nobreakspace 2.2.3\null }).
\end{enumerate}
\end{lemma}
\begin{proof}[prf:cpd-culf-segal]
The equivalence of~\lk{section*.126}{\textup{{\textup  {(i)}}\null }} and~\lk{section*.127}{\textup{{\textup  {(ii)}}\null }} is \lk{proposition.A.5.9}{Proposition\nobreakspace A.5.9\null }.
By the Segal conditions on $X$ and $Y$, all spine naturality squares are cartesian, so \lk{lemma.2.2.6}{Lemma\nobreakspace 2.2.6\null } gives~\lk{section*.128}{\textup{{\textup  {(iii)}}\null }} from~\lk{section*.127}{\textup{{\textup  {(ii)}}\null }}.
Conversely, $d^1\colon[1]\to[2]$ is a map in $\Nec$ by \lk{definition.2.2.2}{Definition\nobreakspace 2.2.2\null }, so~\lk{section*.128}{\textup{{\textup  {(iii)}}\null }} implies~\lk{section*.126}{\textup{{\textup  {(i)}}\null }}.
\end{proof}

\begin{lemma}[Inert functors in the reduced Segal model]
\label{lem:cpd-inert-nerve}
A functor $f\colon C\to D$ in $\Catn{n}$ is inert (\lk{definition.1.2.11}{Definition\nobreakspace 1.2.11\null }) if and only if $N_nf$ is cartesian on necklaces (\lk{definition.2.2.3}{Definition\nobreakspace 2.2.3\null }).
\end{lemma}
\begin{proof}[prf:cpd-inert-nerve]
By \lk{lemma.2.2.7}{Lemma\nobreakspace 2.2.7\null } (cf.\ \cite[{Proposition~3.7, Lemma~4.1, and Lemma~4.3}]{GCKT18}), a map of Segal spaces is cartesian on necklaces if and only if its naturality square on $d^1\colon[1]\to[2]$ is cartesian.
Hence $N_nf$ is cartesian on necklaces if and only if every coordinate row of $N_nf$ is cartesian on $d^1$.

Because each transverse degree $m_r$ is an iterated fibre product of copies of degree~$1$ over degree~$0$ and cartesian squares are closed under limits \cite[{dual of Variant~7.3.8.5, \href{https://kerodon.net/tag/06AZ}{Tag\nobreakspace 06AZ}}]{Lur18}, $d^1$-cartesianness in all rows reduces to rows with transverse indices in $\{0,1\}$.
By reducedness (\lk{definition.1.1.13}{Definition\nobreakspace 1.1.13\null }, \lk{convention.1.1.16}{Convention\nobreakspace 1.1.16\null }), every row with a $0$ in an earlier coordinate is constant, hence cartesian on $d^1$, and all indices after the first $0$ may be set to $0$.
This leaves the rows $[m]\mapsto(N_nC)_{1^i,m,1^{j-i-1},0^{n-j}}$ ($0\leq i<j\leq n$), whose degrees $0$, $1$, and $2$ are $\Map(c_i,C)$, $\Map(c_j,C)$, and $\Map(c_j\amalg_{c_i}c_j,C)$ (\lk{lemma.1.1.23}{Lemma\nobreakspace 1.1.23\null }), with $d_1=\nabla_{i,j}^*$ and $s_0=(\walkingid^{j-i})^*$.
If $f$ is inert, then $f$ is cartesian on every $\nabla_{i,j}$, so $N_nf$ is cartesian on $d^1$ in every row and therefore cartesian on necklaces.
Conversely, if $N_nf$ is cartesian on necklaces, then $N_nf$ is cartesian on $d^1$ in all of these rows, in particular on $\nabla_{i,n}$ for every $0\leq i<n$, so $f$ is inert by \lk{proposition.1.2.14}{Proposition\nobreakspace 1.2.14\null }.
\end{proof}

\begin{lemma}[Relative Segalification]
\label{lem:cpd-relative-segalification}
Let $f\colon X\to Y$ be a map of simplicial spaces that is cartesian on necklaces (\lk{definition.2.2.3}{Definition\nobreakspace 2.2.3\null }).
Then:
\begin{enumerate}[label=\textup{(\roman*)}]
  \item\ilb{item:cpd-relative-segalification-cartesian-units-necklace-cartesian}
    the unit square $X\to\Lseg X$ over $Y\to\Lseg Y$ is cartesian, and $\Lseg f\colon\Lseg X\to\Lseg Y$ is cartesian on necklaces;
  \item\ilb{item:cpd-relative-segalification-commutes-pullbacks}
    for every map $Z\to Y$ of simplicial spaces, the comparison $\Lseg(X\times_YZ)\to\Lseg X\times_{\Lseg Y}\Lseg Z$ is an equivalence;
  \item\ilb{item:cpd-relative-segalification-directional-preserves-necklace-cartesian-maps}
    if a map of $n$-fold simplicial spaces is cartesian on necklaces in every direction, then applying $\Lseg_k$ in each direction $1\leq k\leq n$ preserves that property in every direction.
\end{enumerate}
\end{lemma}
\begin{proof}[prf:cpd-relative-segalification]
\emph{Assertion~\lk{section*.131}{\textup{{\textup  {(i)}}\null }}.}
Since $X(-)\to Y(-)$ is cartesian on $\Nec^{\op}$, \lk{proposition.2.2.4}{Proposition\nobreakspace 2.2.4\null } and descent for colimits in $\Spa$ (\cite[{Corollary~7.7.2.23, \href{https://kerodon.net/tag/05U1}{Tag\nobreakspace 05U1}}]{Lur18}, \cite[{Corollary~7.7.5.10, \href{https://kerodon.net/tag/05VY}{Tag\nobreakspace 05VY}}]{Lur18}) yield $X(T)\simeq Y(T)\times_{(\Lseg Y)_1}(\Lseg X)_1$ for every $T\in\Nec$.
Taking $T=T_1\vee\cdots\vee T_m$ and passing to colimits over $(\Nec^{\op})^m$ by universality of colimits in $\Spa$ \cite[{Corollary~7.7.3.23, \href{https://kerodon.net/tag/05V5}{Tag\nobreakspace 05V5}}]{Lur18} gives $(\Lseg X)_m\simeq(\Lseg Y)_m\times_{(\Lseg Y)_1}(\Lseg X)_1$ along the long-edge map $\lambda_m\colon[1]\to[m]$ ($0\mapsto0$, $1\mapsto m$), and likewise for $m=0$ at $T=\Delta^0$ along $\lambda_0:=s^0\colon[1]\to[0]$.
Every endpoint-preserving map $\alpha\colon[a]\to[b]$ in $\Delta$ ($a,b\geq0$) satisfies $\alpha\circ\lambda_a=\lambda_b$.
Hence the naturality square of $\Lseg f$ on $\alpha$ pastes with the long-edge square of $\lambda_a$ to the long-edge square of $\lambda_b$.
Both long-edge squares are cartesian by the colimit calculation above, so the square on $\alpha$ is cartesian by pullback cancellation \cite[{Proposition~7.6.2.40, \href{https://kerodon.net/tag/03FZ}{Tag\nobreakspace 03FZ}}]{Lur18}.
Since $\Lseg X$ and $\Lseg Y$ are Segal spaces, $\Lseg f$ is cartesian on necklaces by \lk{lemma.2.2.6}{Lemma\nobreakspace 2.2.6\null }.
In the rectangle
\[
  \dg{33}{173.02576pt}{26.31938pt}{26.31938pt}
\]
the outer rectangle is the pullback at $T=\Delta^m$ (\lk{proposition.2.2.4}{Proposition\nobreakspace 2.2.4\null }) and the right square is the pullback just proved, so pullback cancellation \cite[{Proposition~7.6.2.40, \href{https://kerodon.net/tag/03FZ}{Tag\nobreakspace 03FZ}}]{Lur18} makes the left (unit) square cartesian.

\emph{Assertion~\lk{section*.132}{\textup{{\textup  {(ii)}}\null }}.}
For every $T\in\Nec$, $\Map(T,-)$ preserves pullbacks, so $(X\times_YZ)(T)\simeq X(T)\times_{Y(T)}Z(T)$.
By $X(T)\simeq Y(T)\times_{(\Lseg Y)_1}(\Lseg X)_1$ and universality of colimits in $\Spa$ \cite[{Corollary~7.7.3.23, \href{https://kerodon.net/tag/05V5}{Tag\nobreakspace 05V5}}]{Lur18}, \lk{proposition.2.2.4}{Proposition\nobreakspace 2.2.4\null } gives
\[
  \Lseg(X\times_YZ)_1
  \simeq\colim_{T\in\Nec^{\op}}\bigl(X(T)\mathop{\times}_{Y(T)}Z(T)\bigr)
  \simeq(\Lseg X)_1\mathop{\times}_{(\Lseg Y)_1}(\Lseg Z)_1.
\]
Since degree $0$ is preserved by $\Lseg$, the Segal condition yields the equivalence $\Lseg(X\times_YZ)\xrightarrow{\simeq}\Lseg X\times_{\Lseg Y}\Lseg Z$ in all degrees.

\emph{Assertion~\lk{section*.133}{\textup{{\textup  {(iii)}}\null }}.}
Direction $k$ is~\lk{section*.131}{\textup{{\textup  {(i)}}\null }}.
Fix $j\neq k$ and all remaining indices, writing $X_r,Y_r$ for the $k$-rows at $m_j=r$.
For every endpoint-preserving map $\alpha\colon[a]\to[b]$ in direction~$j$, the hypothesis gives $X_b\simeq Y_b\times_{Y_a}X_a$ as $k$-rows, and $X_a\to Y_a$ is cartesian on necklaces in direction~$k$.
Applying~\lk{section*.132}{\textup{{\textup  {(ii)}}\null }} to $X_a\to Y_a$ and $Y_b\to Y_a$ gives $\Lseg_k X_b\simeq\Lseg_k Y_b\times_{\Lseg_k Y_a}\Lseg_k X_a$.

For a spine inclusion $I[b]\to\Delta^b$ in direction $j$, if $b\in\{0,1\}$ then $I[b]\to\Delta^b$ is the identity and the naturality square is cartesian.
For $b\geq2$, define the spine fibre products ($b$ factors each)
\begin{equations*}
  P_X & = & X_1\mathop{\times}_{X_0}\cdots\mathop{\times}_{X_0}X_1, \\
  Q_X & = & (\Lseg_k X)_1\mathop{\times}_{(\Lseg_k X)_0}\cdots\mathop{\times}_{(\Lseg_k X)_0}(\Lseg_k X)_1,
\end{equations*}
and define $P_Y$ and $Q_Y$ identically for $Y$ and $\Lseg_k Y$.
In the commutative rectangle of $k$-rows
\[
  \dg{34}{117.76279pt}{25.09712pt}{25.09712pt}
\]
the left square is the spine pullback for $X\to Y$ in direction $j$, and the right square is the spine fibre product of the cartesian unit squares from~\lk{section*.131}{\textup{{\textup  {(i)}}\null }}.
Pasting both pullbacks \cite[{Proposition~7.6.2.40, \href{https://kerodon.net/tag/03FZ}{Tag\nobreakspace 03FZ}}]{Lur18} yields $X_b\simeq Y_b\times_{Q_Y}Q_X$.
By~\lk{section*.131}{\textup{{\textup  {(i)}}\null }}, the maps $(\Lseg_k X)_1\to(\Lseg_k Y)_1$ and $(\Lseg_k X)_0\to(\Lseg_k Y)_0$ are necklace-cartesian maps between Segal $k$-rows.
Because Segal spaces and cartesian squares in $\Spa$ are closed under limits \cite[{dual of Variant~7.3.8.5, \href{https://kerodon.net/tag/06AZ}{Tag\nobreakspace 06AZ}}]{Lur18}, $Q_X\to Q_Y$ is a necklace-cartesian map between Segal $k$-rows, and in particular $\Lseg_k Q_X\simeq Q_X$ and $\Lseg_k Q_Y\simeq Q_Y$.
By naturality of the unit $\id\to\Lseg_k$, the horizontal composites in the rectangle factor as the units followed by the spine maps of $\Lseg_k X$ and $\Lseg_k Y$:
\begin{equations*}[c]
  X_b \longrightarrow (\Lseg_k X)_b \longrightarrow Q_X, \\
  Y_b \longrightarrow (\Lseg_k Y)_b \longrightarrow Q_Y.
\end{equations*}
Applying~\lk{section*.132}{\textup{{\textup  {(ii)}}\null }} to $Q_X\to Q_Y$ and $Y_b\to Q_Y$ gives the spine pullback
\[
  (\Lseg_k X)_b\simeq(\Lseg_k Y)_b\mathop{\times}_{Q_Y}Q_X.
\]
Thus $\Lseg_k X\to\Lseg_k Y$ is cartesian on every spine inclusion in direction $j$, and therefore cartesian on necklaces in direction $j$ (\lk{lemma.2.2.6}{Lemma\nobreakspace 2.2.6\null }).
\end{proof}

\section{The nerve of a cell attachment}\label{sec:cpd-attachment-nerve}

For $n\geq1$, the nerve of an attachment $B[\pi]$ of $n$-cells to an $(\infty,n)$-category $B$ is the ordered directional Segalification of the pointwise pushout of nerves, with no further completion (\lk{theorem.2.3.22}{Theorem\nobreakspace 2.3.22\null }).
The proof grades the pushout by the array nerve of a free commutative monoid (\lk{construction.2.3.6}{Construction\nobreakspace 2.3.6\null }) and uses that Segalification preserves pullbacks along necklace-cartesian maps (\lk{section*.132}{Lemma\nobreakspace 2.2.9\null \nobreakspace\textup{{\textup  {(ii)}}\null }}).

\begin{lemma}[Space tensors of nerves]
\label{lem:cpd-nerve-space-tensors}
For every $n\geq0$, $E\in\Spa$, and $A\in\Catn{n}$, the map
\[
  E\times N_nA\longrightarrow N_n(E\times A)
\]
induced by applying $N_n$ to the colimit cocone of the constant $E$-diagram at $A$ (\lk{notation.1.1.8}{Notation\nobreakspace 1.1.8\null }) is an equivalence of $n$-fold simplicial spaces.
\end{lemma}
\begin{proof}[prf:cpd-nerve-space-tensors]
The pointwise product $E\times N_nA$ is a reduced complete Segal space: the constant nerve on $E$ is local (\lk{section*.54}{Proposition\nobreakspace 1.1.24\null \nobreakspace\textup{{\textup  {(i)}}\null }}), and the essential image of the right adjoint $N_n$ is closed under products (\lk{theorem.A.3.6}{Theorem\nobreakspace A.3.6\null }).
For every $D\in\Catn{n}$, the pointwise tensor universal property and full faithfulness of $N_n$ give
\[
  \Map_{\Fun((\Delta^{\op})^n,\Spa)}(E\times N_nA,N_nD)
  \simeq\Map_{\Spa}\bigl(E,\Map_{\Catn{n}}(A,D)\bigr).
\]
Thus the category represented by $E\times N_nA$ is the tensor $E\times A$ of \lk{lemma.1.1.9}{Lemma\nobreakspace 1.1.9\null }.
\end{proof}

\begin{hypothesis}[A top-dimensional cell attachment]
\label{hyp:cpd-top-attachment}
Let $n\geq1$, let $B\in\Catn{n}$, let $E\in\Spa$, and let $\pi\colon E\to\Map(\partial c_n,B)$ be a map of spaces, with cell attachment $B[\pi]=B\amalg_{E\times\partial c_n}(E\times c_n)$, pushout leg $\mathrm{in}_B\colon B\to B[\pi]$, and top-cell map $\gamma_\pi\colon E\to\Map(c_n,B[\pi])$ (\lk{definition.2.1.1}{Definition\nobreakspace 2.1.1\null }).
\end{hypothesis}

\begin{notation}[Pointwise nerve of a cell attachment]
\label{not:cpd-attachment-nerve}
Under \lk{hypothesis.2.3.2}{Hypothesis\nobreakspace 2.3.2\null }, write
\[
  N_n^{\mathrm{pw}}(B,\pi)=N_nB\mathop{\amalg}_{E\times N_n\partial c_n}(E\times N_nc_n)
\]
for the pointwise pushout in $\Fun((\Delta^{\op})^n,\Spa)$.
\end{notation}

\begin{notation}[Free commutative monoids]
\label{not:cpd-free-cmon}
For $E\in\Spa$, write $\mathbb F(E)$ for the free commutative monoid in $\Spa$ on $E$, in the model
\[
  \mathbb F(E)=\coprod_{d\geq0}(E^d)_{h\fS_d},
  \qquad \deg\colon\mathbb F(E)\longrightarrow\N
\]
of \cite[{Lemma~2.1.2(3)}]{BS26}, with operation given by disjoint union and grading given by cardinality.
\end{notation}

\begin{definition}[The Segal cut functor]
\label{def:cpd-cut-functor}
Let $\Phi_1\colon\Delta^{\op}\to\Fin_*$ be the \emph{Segal cut functor} with $\Phi_1([m])=\{1,\ldots,m\}_+$: for $\theta\colon[a]\to[b]$ in $\Delta$ and $s\in\{1,\ldots,b\}$, using the action \lk{equation.1.2}{Equation\nobreakspace 1.2\null } on $\Delta^1$ (\lk{section*.46}{Lemma\nobreakspace 1.1.19\null \nobreakspace\textup{{\textup  {(i)}}\null }}), put $\Phi_1(\theta)(s)=t$ if $\theta^*(\mathrm{st}_s)=\mathrm{st}_t$ ($1\leq t\leq a$) and $\Phi_1(\theta)(s)=+$ if $\theta^*(\mathrm{st}_s)\in\{\const_0,\const_1\}$.
For every $n\geq1$, define $\Phi_n=\wedge\circ\Phi_1^n\colon(\Delta^{\op})^n\to\Fin_*$, and write
\[
  \Phi_n^\circ(m_1,\ldots,m_n)=\prod_{i=1}^n\{1,\ldots,m_i\},
  \qquad \Phi_n(\mathbf m)=\Phi_n^\circ(\mathbf m)_+.
\]
\end{definition}

\begin{construction}[Array nerves of commutative monoids]
\label{con:cpd-array-nerve}
Regard a commutative monoid $M\in\CMon(\Spa)$ as a Segal functor $M\colon\Fin_*\to\Spa$ with $M(\langle k\rangle)\simeq M^k$ (as in \cite[{\S2.1}]{BS26}).
For every $r\geq1$, its \emph{$r$-fold array nerve} is
\[
  G_M^{(r)}=M\circ\Phi_r\colon(\Delta^{\op})^r\longrightarrow\Spa,
  \qquad G_M^{(r)}(\mathbf m)\simeq M^{\Phi_r^\circ(\mathbf m)}\simeq M^{m_1\cdots m_r}
\]
(\lk{definition.2.3.5}{Definition\nobreakspace 2.3.5\null }), with $G_M^{(0)}=M$.
When the dimension $n\geq1$ is understood, write $G_M=G_M^{(n)}$, and write $\operatorname{Bar}_\bullet(M)=G_M^{(1)}\in\Fun(\Delta^{\op},\Spa)$ for the \emph{bar construction} of $M$.
\end{construction}

\begin{lemma}[Homotopy equivalences of the bar construction of a commutative monoid]
\label{lem:cpd-bar-hoequiv}
Let $N\in\CMon(\Spa)$ with unit submonoid $N^\times\subseteq N$ (the union of path components invertible in the commutative monoid $\pi_0(N)$) and bar construction $\operatorname{Bar}_\bullet(N)=G_N^{(1)}\in\Seg(\Delta)$ (\lk{construction.2.3.6}{Construction\nobreakspace 2.3.6\null }).
Then restriction along $\Delta^1\hookrightarrow\mathrm{N}J$ induces an equivalence
\[
  \Map_{\Fun(\Delta^{\op},\Spa)}\bigl(\mathrm{N}J,\operatorname{Bar}_\bullet(N)\bigr)
  \xrightarrow{\ \simeq\ }
  \operatorname{Bar}_1(N)^{\mathrm{eq}}
  \;\simeq\;
  N^\times
\]
under $\operatorname{Bar}_1(N)\simeq N$, carrying the constant map at $0\in\operatorname{Bar}_0(N)\simeq\ast$ to $0\in N^\times$.
In particular, $\operatorname{Bar}_\bullet(N)$ is complete (\lk{proposition.A.3.12}{Proposition\nobreakspace A.3.12\null }) if and only if $N^\times\simeq\ast$.
\end{lemma}
\begin{proof}[prf:cpd-bar-hoequiv]
By \lk{construction.2.3.6}{Construction\nobreakspace 2.3.6\null }, $\operatorname{Bar}_\bullet(N)$ is a Segal space with $\operatorname{Bar}_0(N)\simeq\ast$, $\operatorname{Bar}_1(N)\simeq N$, and $\operatorname{Bar}_2(N)\simeq N\times N$, where $d_0,d_2\colon\operatorname{Bar}_2(N)\to\operatorname{Bar}_1(N)$ are the two projections, $d_1\colon\operatorname{Bar}_2(N)\to\operatorname{Bar}_1(N)$ is the multiplication $\mu\colon N\times N\to N$, and $s_0\colon\operatorname{Bar}_0(N)\to\operatorname{Bar}_1(N)$ selects the unit $0\in N$.
Since $\operatorname{Bar}_0(N)\simeq\ast$, the homotopy category $\mathrm{ho}(\operatorname{Bar}_\bullet(N))$ is equivalent to the one-object category with endomorphism monoid $\pi_0(N)$ and identity $[0]\in\pi_0(N)$.
Hence a point $x\in\operatorname{Bar}_1(N)\simeq N$ is a homotopy equivalence in $\operatorname{Bar}_\bullet(N)$ (i.e.\ invertible in $\mathrm{ho}(\operatorname{Bar}_\bullet(N))$) if and only if $[x]\in\pi_0(N)$ is invertible, so $\operatorname{Bar}_1(N)^{\mathrm{eq}}\subseteq\operatorname{Bar}_1(N)$ is precisely the union of invertible components $N^\times\subseteq N$.
Applying \lk{proposition.A.3.11}{Proposition\nobreakspace A.3.11\null } yields $\Map(\mathrm{N}J,\operatorname{Bar}_\bullet(N))\xrightarrow{\simeq}N^\times$, sending the degenerate map at $\ast\in\operatorname{Bar}_0(N)$ to $s_0(\ast)=0\in N^\times$.
By \lk{proposition.A.3.12}{Proposition\nobreakspace A.3.12\null }, completeness of $\operatorname{Bar}_\bullet(N)$ requires $s_0\colon\ast\simeq\operatorname{Bar}_0(N)\to\Map(\mathrm{N}J,\operatorname{Bar}_\bullet(N))\simeq N^\times$ to be an equivalence, which holds if and only if $N^\times\simeq\ast$.
\end{proof}

\begin{lemma}[Array nerves of commutative monoids with trivial units are complete Segal]
\label{lem:cpd-array-nerve}
Let $n\geq1$ and let $M\in\CMon(\Spa)$ satisfy $M^\times\simeq\ast$.
Then the $n$-fold array nerve $G_M$ (\lk{construction.2.3.6}{Construction\nobreakspace 2.3.6\null }) is a reduced complete $n$-fold Segal space (\lk{definition.1.1.13}{Definition\nobreakspace 1.1.13\null }), and $0\colon\ast\to G_M$ is cartesian on necklaces in every direction (\lk{definition.2.2.3}{Definition\nobreakspace 2.2.3\null }).
\end{lemma}
\begin{proof}[prf:cpd-array-nerve]
If some $m_i=0$, then $\Phi_n^\circ(\mathbf m)=\varnothing$ and $G_M(\mathbf m)\simeq M(\langle0\rangle)\simeq\ast$, so $G_M$ is reduced.
With all indices except coordinate~$r$ fixed and $K=\prod_{j\neq r}m_j$, the definition $\Phi_n=\wedge\circ\Phi_1^n$ identifies the $r$-th row of $G_M$ with $\operatorname{Bar}_\bullet(M^K)$, which is a Segal space.
Consider a completeness row $(m_1,\ldots,m_{i-1},\bullet,0,\ldots,0)$ of $G_M$.
For $i<n$, this row is constant at $\ast$, hence complete.
For $i=n$, this row is $\operatorname{Bar}_\bullet(M^{m_1\cdots m_{n-1}})$; since $(M^{m_1\cdots m_{n-1}})^\times\simeq(M^\times)^{m_1\cdots m_{n-1}}\simeq\ast$, \lk{lemma.2.3.7}{Lemma\nobreakspace 2.3.7\null } gives
\[
  \Map\bigl(\mathrm{N}J,\operatorname{Bar}_\bullet(M^{m_1\cdots m_{n-1}})\bigr)
  \simeq(M^{m_1\cdots m_{n-1}})^\times\simeq\ast,
\]
so this row is complete (\lk{proposition.A.3.12}{Proposition\nobreakspace A.3.12\null }).
Hence $G_M$ is a reduced complete $n$-fold Segal space.

For necklace-cartesianness of $0\colon\ast\to G_M$, fix a coordinate $r$ and set $N=M^K\in\CMon(\Spa)$, so $N^\times\simeq(M^\times)^K\simeq\ast$.
By \lk{proposition.A.5.6}{Proposition\nobreakspace A.5.6\null }, the inclusion $N^\times\hookrightarrow N$ is equifibered.
Since $N^\times\simeq\ast$, \lk{proposition.A.5.7}{Proposition\nobreakspace A.5.7\null } shows that the induced map $0\colon\ast\to\operatorname{Bar}_\bullet(N)$ is cartesian on all endpoint-preserving ordinal maps.
Hence it is cartesian on necklaces by \lk{lemma.2.2.7}{Lemma\nobreakspace 2.2.7\null }.
\end{proof}

\begin{lemma}[Natural numbers and free commutative monoids have trivial units]
\label{lem:cpd-trivial-units}
For every $E\in\Spa$, we have $\N^\times\simeq\ast$ and $\mathbb F(E)^\times\simeq\ast$ (\lk{notation.2.3.4}{Notation\nobreakspace 2.3.4\null }).
\end{lemma}
\begin{proof}[prf:cpd-trivial-units]
Nonnegativity in $\N$ gives $\N^\times=\{0\}\simeq\ast$.
Since $\deg\colon\mathbb F(E)\to\N$ is a homomorphism of commutative monoids with $\deg^{-1}(0)\simeq\ast$, every invertible element of $\mathbb F(E)$ lies in $\deg^{-1}(0)$, so $\mathbb F(E)^\times\simeq\ast$.
\end{proof}

\begin{definition}[Delooping of a commutative monoid with trivial units]
\label{def:cpd-deloop-monoid}
Let $M\in\CMon(\Spa)$ satisfy $M^\times\simeq\ast$.
For $d=0$, set $\Bdeloop{0}M=M\in\Catn{0}=\Spa$.
For $d\geq1$, let $\Bdeloop{d}M\in\Catn{d}$ be the $(\infty,d)$-category with $N_d(\Bdeloop{d}M)\simeq G_M$ (\lk{lemma.2.3.8}{Lemma\nobreakspace 2.3.8\null }, \lk{theorem.A.3.6}{Theorem\nobreakspace A.3.6\null }), functorially in $M$ via $G_{(-)}$ (\lk{construction.2.3.6}{Construction\nobreakspace 2.3.6\null }).
For every $d\geq0$ we have $\Map(c_d,\Bdeloop{d}M)\simeq M$ naturally in $M$.
\end{definition}

\begin{definition}[The $n$-fold delooping $\Bdeloop{n}\N$]
\label{def:cpd-deloop-n}
The delooping of \lk{definition.2.3.10}{Definition\nobreakspace 2.3.10\null } at $M=\N$ is $\Bdeloop{n}\N\in\Catn{n}$ (\lk{lemma.2.3.9}{Lemma\nobreakspace 2.3.9\null }).
\end{definition}

\begin{lemma}[Cells of $\Bdeloop{n}\N$]
\label{lem:cpd-deloop-cells}
Let $n\geq1$, with $\Bdeloop{n}\N\in\Catn{n}$ as in \lk{definition.2.3.11}{Definition\nobreakspace 2.3.11\null }.
\begin{enumerate}[label=\textup{(\roman*)}]
  \item\ilb{item:cpd-deloop-cells-truncation}
    $(\Bdeloop{n}\N)_{\leq n-1}\simeq\{\bullet\}$.
  \item\ilb{item:cpd-deloop-cells-top}
    $\Map(c_n,\Bdeloop{n}\N)\simeq\N$.
  \item\ilb{item:cpd-deloop-cells-identities}
    $1_y=0$ for every $(n-1)$-cell $y$ of $\Bdeloop{n}\N$.
  \item\ilb{item:cpd-deloop-cells-composition}
    $z\circ_iy=z+y$ for every $0\leq i<n$ and every composable pair $(y,z)$ of $n$-cells of $\Bdeloop{n}\N$ in direction $i$.
\end{enumerate}
\end{lemma}
\begin{proof}[prf:cpd-deloop-cells]
Restricting $G_{\N}$ to $m_n=0$ gives the constant functor at $\ast$, yielding~\lk{section*.139}{\textup{{\textup  {(i)}}\null }} by \lk{section*.54}{Proposition\nobreakspace 1.1.24\null \nobreakspace\textup{{\textup  {(i)}}\null }}.
Evaluating at $1^n$ gives $\Map(c_n,\Bdeloop{n}\N)\simeq G_{\N}(1^n)=\N$, proving~\lk{section*.140}{\textup{{\textup  {(ii)}}\null }}.
By \lk{lemma.1.1.23}{Lemma\nobreakspace 1.1.23\null }, $\walkingid^*$ is $s_0\colon G_{\N}(1^{n-1},0)=\ast\to G_{\N}(1^n)=\N$, whose value is $0$, proving~\lk{section*.141}{\textup{{\textup  {(iii)}}\null }}.
Likewise, by \lk{lemma.1.1.23}{Lemma\nobreakspace 1.1.23\null }, $\nabla_{i,n}^*$ is $d_1\colon\N\times\N\to\N$ at $(1^i,2,1^{n-i-1})$, which is addition, proving~\lk{section*.142}{\textup{{\textup  {(iv)}}\null }}.
\end{proof}

\begin{definition}[Box boundary inclusions]
\label{def:cpd-box-boundary}
For every $n\geq1$, the \emph{$n$-fold box boundary inclusion} in $\sSet_n$ (\lk{notation.1.1.17}{Notation\nobreakspace 1.1.17\null }, \lk{definition.1.1.18}{Definition\nobreakspace 1.1.18\null }) is the iterated pushout-product
\[
  \partial_n^\square=(\partial_1^\square)^{\mathbin{\square}n}\colon
  \partial\bigl(\Delta^{1,\boxtimes n}\bigr)\hookrightarrow\Delta^{1,\boxtimes n},
\]
where $\Delta^{1,\boxtimes n}=\Delta^1\boxtimes\cdots\boxtimes\Delta^1$.
\end{definition}

\begin{lemma}[Connected colimits and the pushout square of simplicial suspension]
\label{lem:cpd-suspension-pushout-product}
For every $d\geq1$, the simplicial suspension functor $\Sigma^\Delta\colon\sSet_{d-1}\to\sSet_d$ (\lk{definition.1.1.18}{Definition\nobreakspace 1.1.18\null }) preserves all connected colimits (in particular all pushouts) and all degreewise injections.
Moreover, for every morphism $f\colon X\to Y$ in $\sSet_{d-1}$, there is a natural pushout square in $\sSet_d$:
\[
  \dg{35}{238.75758pt}{30.51176pt}{30.51176pt}
\]
\end{lemma}
\begin{proof}[prf:cpd-suspension-pushout-product]
In $\sSet_d$, colimits are computed pointwise in $\Set$, where product with a fixed set preserves all colimits and constant functors preserve connected colimits.
Colimits commute with colimits \cite[{Variant~7.3.8.5, \href{https://kerodon.net/tag/06AZ}{Tag\nobreakspace 06AZ}}]{Lur18} and the corner $\partial\Delta^1$ is constant, so $\Sigma^\Delta$ preserves connected colimits and therefore pushouts.
The summand formula of \lk{section*.47}{Lemma\nobreakspace 1.1.19\null \nobreakspace\textup{{\textup  {(ii)}}\null }} shows that $\Sigma^\Delta$ also preserves degreewise injections.

For a morphism $f\colon X\to Y$ in $\sSet_{d-1}$, consider the commutative diagram in $\sSet_d$:
\[
  \dg{36}{311.5905pt}{45.94423pt}{44.16895pt}
\]
The top-left square is a pushout by definition, and the top horizontal composite rectangle is \lk{equation.1.1}{Equation\nobreakspace 1.1\null } for $X$, so pushout cancellation shows that the top-right square is a pushout.
Since the vertical composite in the middle column of objects is $\partial_1^\square\boxtimes\id_Y$, the outer rectangle in the right-hand two columns is \lk{equation.1.1}{Equation\nobreakspace 1.1\null } for $Y$; pushout cancellation then shows that the bottom-right square is a pushout.
\end{proof}

\begin{lemma}[Globe boundary inclusions as pushouts of box boundary inclusions]
\label{lem:cpd-globe-box-pushout}
Let $n\geq1$.
The boundary inclusion $N_n\partial c_n\hookrightarrow N_nc_n$ (\lk{section*.58}{Lemma\nobreakspace 1.1.27\null \nobreakspace\textup{{\textup  {(ii)}}\null }}) is isomorphic in $\sSet_n$ to $(\Sigma^\Delta)^n(\varnothing\hookrightarrow\ast)$ (\lk{definition.1.1.18}{Definition\nobreakspace 1.1.18\null }).
Under the isomorphisms $N_nc_{n-1}\cong(\Sigma^\Delta)^{n-1}(\ast)$ and $N_nc_n\cong(\Sigma^\Delta)^{n-1}(\Delta^1)$ with $\ast,\Delta^1\in\sSet_1$, the hemisphere inclusions $N_n\sigma_{n-1}^-$ and $N_n\sigma_{n-1}^+$ identify with $(\Sigma^\Delta)^{n-1}(\const_0)$ and $(\Sigma^\Delta)^{n-1}(\const_1)$, respectively.
Furthermore, $N_n\partial c_n\hookrightarrow N_nc_n$ fits into a pointwise pushout square in $\sSet_n$ and in $\Fun((\Delta^{\op})^n,\Spa)$:
\[
  \dg{37}{131.39209pt}{30.44307pt}{30.44307pt}
\]
where $\partial_n^\square$ is the box boundary inclusion of \lk{definition.2.3.13}{Definition\nobreakspace 2.3.13\null }.
\end{lemma}
\begin{proof}[prf:cpd-globe-box-pushout]
\emph{Step~1: $(N_n\partial c_n\hookrightarrow N_nc_n)\cong(\Sigma^\Delta)^n(\varnothing\hookrightarrow\ast)$ and hemisphere inclusions.}
We induct on $n\geq1$.
For $n=1$, \lk{section*.58}{Lemma\nobreakspace 1.1.27\null \nobreakspace\textup{{\textup  {(ii)}}\null }} identifies $N_1\partial c_1=\partial\Delta^1=\Sigma^\Delta(\varnothing)$ and $N_1c_1=\Delta^1=\Sigma^\Delta(\ast)$, matching $\Sigma^\Delta(\varnothing\hookrightarrow\ast)$, and identifies $N_1\sigma_0^-,N_1\sigma_0^+\colon\ast\to\Delta^1$ with $\const_0$ and $\const_1$, respectively.
Assume $n\geq2$.
Since $c_n=\Sigma(c_{n-1})$ with $\sigma_{n-1}^\pm=\Sigma^{n-1}(\sigma_0^\pm)$ (\lk{notation.1.1.10}{Notation\nobreakspace 1.1.10\null }), \lk{section*.47}{Lemma\nobreakspace 1.1.19\null \nobreakspace\textup{{\textup  {(ii)}}\null }} gives $N_nc_n\cong\Sigma^\Delta(N_{n-1}c_{n-1})\cong(\Sigma^\Delta)^n(\ast)$ and identifies $N_n\sigma_{n-1}^\pm\colon N_nc_{n-1}\to N_nc_n$ with $(\Sigma^\Delta)^{n-1}(\const_0)$ and $(\Sigma^\Delta)^{n-1}(\const_1)\colon(\Sigma^\Delta)^{n-1}(\ast_{\sSet_1})\to(\Sigma^\Delta)^{n-1}(\Delta^1)$, where $\ast_{\sSet_1}\in\sSet_1$ is the terminal simplicial set.
For every compact gaunt strict $(n-1)$-category $C$, viewing $C$ as a compact gaunt strict $n$-category yields a nerve constant in the last coordinate, so $N_nC\cong N_{n-1}C\boxtimes\ast_{\sSet_1}$ (\lk{definition.1.1.15}{Definition\nobreakspace 1.1.15\null }, \lk{theorem.A.3.6}{Theorem\nobreakspace A.3.6\null }).
Because $\Sigma^\Delta$ acts on the first coordinate, the summand formula of \lk{section*.47}{Lemma\nobreakspace 1.1.19\null \nobreakspace\textup{{\textup  {(ii)}}\null }} gives $\Sigma^\Delta(Z\boxtimes\ast_{\sSet_1})\cong\Sigma^\Delta(Z)\boxtimes\ast_{\sSet_1}$ naturally in $Z\in\sSet_e$ for every $e\geq0$, and by iteration $(\Sigma^\Delta)^{n-1}(Z\boxtimes\ast_{\sSet_1})\cong(\Sigma^\Delta)^{n-1}(Z)\boxtimes\ast_{\sSet_1}$.
Taking $Z=\varnothing\in\sSet_0$ and applying the induction hypothesis yields the isomorphisms
\[
  N_n\partial c_{n-1}
  \cong N_{n-1}\partial c_{n-1}\boxtimes\ast_{\sSet_1}
  \cong(\Sigma^\Delta)^{n-1}(\varnothing)\boxtimes\ast_{\sSet_1}
  \cong(\Sigma^\Delta)^{n-1}(\varnothing\boxtimes\ast_{\sSet_1})
  =(\Sigma^\Delta)^{n-1}(\varnothing_{\sSet_1}).
\]
Applying the pushout-preserving functor $(\Sigma^\Delta)^{n-1}$ (\lk{lemma.2.3.14}{Lemma\nobreakspace 2.3.14\null }) to the pushout $\partial\Delta^1=\ast_{\sSet_1}\amalg_{\varnothing_{\sSet_1}}\ast_{\sSet_1}\hookrightarrow\Delta^1$ with legs $\const_0$ and $\const_1$ gives the isomorphisms (\lk{section*.58}{Lemma\nobreakspace 1.1.27\null \nobreakspace\textup{{\textup  {(ii)}}\null }})
\[
  N_n\partial c_n
  \cong N_nc_{n-1}\mathop{\amalg}_{N_n\partial c_{n-1}}N_nc_{n-1}
  \cong(\Sigma^\Delta)^{n-1}(\partial\Delta^1)
  =(\Sigma^\Delta)^n(\varnothing),
\]
compatibly with the inclusion into $N_nc_n\cong(\Sigma^\Delta)^{n-1}(\Delta^1)=(\Sigma^\Delta)^n(\ast)$.

\emph{Step~2: the box pushout square.}
We induct on $n\geq1$.
For $n=1$, the map $\partial_1^\square\colon\partial\Delta^1\hookrightarrow\Delta^1$ is already $N_1\partial c_1\hookrightarrow N_1c_1$.
For $n\geq2$, the induction hypothesis exhibits $N_{n-1}\partial c_{n-1}\hookrightarrow N_{n-1}c_{n-1}$ as a pushout of $\partial_{n-1}^\square$ in $\sSet_{n-1}$.
Applying the pushout-preserving functor $\Sigma^\Delta$ (\lk{lemma.2.3.14}{Lemma\nobreakspace 2.3.14\null }) exhibits $N_n\partial c_n\hookrightarrow N_nc_n$ as a pushout of $\Sigma^\Delta(\partial_{n-1}^\square)$, which by \lk{lemma.2.3.14}{Lemma\nobreakspace 2.3.14\null } is a pushout of $\partial_1^\square\mathbin{\square}\partial_{n-1}^\square=\partial_n^\square$; pasting the two pushouts gives the required pushout in $\sSet_n$.
Because $\partial_1^\square$ is a degreewise injection of sets, the iterated pushout-product $\partial_n^\square$ is a degreewise injection of sets, so the same square is a pointwise pushout in $\Fun((\Delta^{\op})^n,\Spa)$ by \lk{lemma.1.1.6}{Lemma\nobreakspace 1.1.6\null }.
\end{proof}

\begin{proposition}[The simplicial circle cut functor]
\label{prop:cpd-simplicial-circle-cut}
Write $\Delta^1/\partial\Delta^1\colon\Delta^{\op}\to\Fin_*$ for the pointed simplicial finite set collapsing $\partial\Delta^1=\{\const_0,\const_1\}$ to the basepoint~$+$.
\begin{enumerate}[label=\textup{(\roman*)}]
  \item\ilb{item:cpd-simplicial-circle-cut-match}
    Sending $r\in\{1,\ldots,m\}$ to $\mathrm{st}_r\in\Delta^1_m\setminus\partial\Delta^1_m$ (\lk{definition.1.1.18}{Definition\nobreakspace 1.1.18\null }) and $+$ to $+$ defines an isomorphism $\Phi_1\xrightarrow{\cong}\Delta^1/\partial\Delta^1$ in $\Fun(\Delta^{\op},\Fin_*)$ (\lk{definition.2.3.5}{Definition\nobreakspace 2.3.5\null }), and hence for every $n\geq1$ an isomorphism $\Phi_n\xrightarrow{\cong}(\Delta^1/\partial\Delta^1)^{\wedge_{\mathrm{ext}}n}=\wedge\circ(\Delta^1/\partial\Delta^1)^n$ in $\Fun((\Delta^{\op})^n,\Fin_*)$.
  \item\ilb{item:cpd-simplicial-circle-cut-quotient}
    For every $n\geq1$, the isomorphisms induced by the pushout square of \lk{lemma.2.3.15}{Lemma\nobreakspace 2.3.15\null } and by~\lk{section*.146}{\textup{{\textup  {(i)}}\null }} yield isomorphisms in $\Fun((\Delta^{\op})^n,\Fin_*)$:
    \[
      (N_nc_n)/(N_n\partial c_n)
      \cong\Delta^{1,\boxtimes n}/\partial\bigl(\Delta^{1,\boxtimes n}\bigr)
      \cong\Phi_n.
    \]
\end{enumerate}
\end{proposition}
\begin{proof}[prf:cpd-simplicial-circle-cut]
\emph{Assertion~\lk{section*.146}{\textup{{\textup  {(i)}}\null }}.}
At every $[m]\in\Delta^{\op}$, we have $\Delta^1_m/\partial\Delta^1_m=\{\mathrm{st}_1,\ldots,\mathrm{st}_m\}_+$ (\lk{section*.46}{Lemma\nobreakspace 1.1.19\null \nobreakspace\textup{{\textup  {(i)}}\null }}).
By \lk{definition.2.3.5}{Definition\nobreakspace 2.3.5\null } and \lk{equation.1.2}{Equation\nobreakspace 1.2\null }, sending $r\mapsto\mathrm{st}_r$ and $+\mapsto+$ intertwines $\Phi_1$ with $\Delta^1/\partial\Delta^1$.
Taking the $n$-fold external smash power gives $\Phi_n\cong(\Delta^1/\partial\Delta^1)^{\wedge_{\mathrm{ext}}n}$.

\emph{Assertion~\lk{section*.147}{\textup{{\textup  {(ii)}}\null }}.}
For all subset inclusions $A_0\hookrightarrow A$ and $B_0\hookrightarrow B$ in $\Set$, the smash product $(A/A_0)\wedge(B/B_0)$ in $\Set_*$ is isomorphic to $(A\times B)/((A_0\times B)\cup(A\times B_0))$.
Iterating this isomorphism on $\partial_1^\square\colon\partial\Delta^1\hookrightarrow\Delta^1$ yields $\Delta^{1,\boxtimes n}/\partial(\Delta^{1,\boxtimes n})\cong(\Delta^1/\partial\Delta^1)^{\wedge_{\mathrm{ext}}n}\cong\Phi_n$ by~\lk{section*.146}{\textup{{\textup  {(i)}}\null }}.
Pasting the pushout square of \lk{lemma.2.3.15}{Lemma\nobreakspace 2.3.15\null } with the pushout along the collapse $N_n\partial c_n\to\ast$ gives $(N_nc_n)/(N_n\partial c_n)\cong\Delta^{1,\boxtimes n}/\partial(\Delta^{1,\boxtimes n})\cong\Phi_n$.
\end{proof}

\begin{lemma}[Rows of a pointwise attachment]
\label{lem:cpd-raw-attachment}
Assume \lk{hypothesis.2.3.2}{Hypothesis\nobreakspace 2.3.2\null }, and write $W=N_n^{\mathrm{pw}}(B,\pi)$ (\lk{notation.2.3.3}{Notation\nobreakspace 2.3.3\null }).
\begin{enumerate}[label=\textup{(\roman*)}]
  \item\ilb{item:cpd-raw-attachment-complementary-grid-cells}
    The complement of the degreewise injection $N_n\partial c_n\hookrightarrow N_nc_n$ (\lk{section*.58}{Lemma\nobreakspace 1.1.27\null \nobreakspace\textup{{\textup  {(ii)}}\null }}) at $\mathbf m\in(\Delta^{\op})^n$ is $\Phi_n^\circ(\mathbf m)$ (\lk{definition.2.3.5}{Definition\nobreakspace 2.3.5\null }), on which $(\Delta^{\op})^n$ acts via $\Phi_n$, taking values in $N_n\partial c_n$ exactly where $\Phi_n$ sends an element to~$+$.
    The pointwise pushout $W$ is reduced with
    \[
      W_{\mathbf m}\simeq(N_nB)_{\mathbf m}\amalg\coprod_{\mathbf s\in\Phi_n^\circ(\mathbf m)}E.
    \]
  \item\ilb{item:cpd-raw-attachment-simplicial-rows}
    For every $1\leq k\leq n$ and every transverse multi-index $\mathbf m_{\neq k}\in(\Delta^{\op})^{n-1}$, set $E_{\mathbf m_{\neq k}}=E\times\Phi_{n-1}^\circ(\mathbf m_{\neq k})$ (with $\Phi_0^\circ=\ast$).
    The first formula below is a pointwise pushout in both $\Fun(\Delta^{\op},\Set)$ and $\Fun(\Delta^{\op},\Spa)$; the second is a pointwise pushout in $\Fun(\Delta^{\op},\Spa)$:
    \begin{equations*}[rL]
      (N_nc_n)_{\mathbf m_{\neq k},\bullet}
      &\cong(N_n\partial c_n)_{\mathbf m_{\neq k},\bullet}\mathop{\amalg}_{\Phi_{n-1}^\circ(\mathbf m_{\neq k})\times\partial\Delta^1}\bigl(\Phi_{n-1}^\circ(\mathbf m_{\neq k})\times\Delta^1\bigr),\\
      W_{\mathbf m_{\neq k},\bullet}
      &\simeq(N_nB)_{\mathbf m_{\neq k},\bullet}\mathop{\amalg}_{E_{\mathbf m_{\neq k}}\times\partial\Delta^1}(E_{\mathbf m_{\neq k}}\times\Delta^1).
    \end{equations*}
\end{enumerate}
\end{lemma}
\begin{proof}[prf:cpd-raw-attachment]
\emph{Assertion~\lk{section*.149}{\textup{{\textup  {(i)}}\null }}.}
By \lk{section*.147}{Proposition\nobreakspace 2.3.16\null \nobreakspace\textup{{\textup  {(ii)}}\null }}, $(N_nc_n)/(N_n\partial c_n)\cong\Phi_n$ in $\Fun((\Delta^{\op})^n,\Fin_*)$.
Thus the complement of $N_n\partial c_n\hookrightarrow N_nc_n$ at $\mathbf m$ is $\Phi_n^\circ(\mathbf m)$ with action $\Phi_n$.
Since $E\times-$ preserves coproducts, $E\times(N_n\partial c_n)_{\mathbf m}\to E\times(N_nc_n)_{\mathbf m}$ is the inclusion of a summand with complement $\coprod_{\mathbf s\in\Phi_n^\circ(\mathbf m)}E$.
Its pushout along $E\times(N_n\partial c_n)_{\mathbf m}\to(N_nB)_{\mathbf m}$ is $W_{\mathbf m}\simeq(N_nB)_{\mathbf m}\amalg\coprod_{\mathbf s\in\Phi_n^\circ(\mathbf m)}E$.
Whenever there exists $1\leq i\leq n$ with $m_i=0$, we have $\Phi_1^\circ(m_i)=\varnothing$ and hence $\Phi_n^\circ(\mathbf m)=\varnothing$, so $W_{\mathbf m}\simeq(N_nB)_{\mathbf m}$; since $N_nB$ is reduced (\lk{definition.1.1.13}{Definition\nobreakspace 1.1.13\null }, \lk{convention.1.1.16}{Convention\nobreakspace 1.1.16\null }), $W$ is reduced.

\emph{Assertion~\lk{section*.150}{\textup{{\textup  {(ii)}}\null }}.}
Fix $1\leq k\leq n$ and $\mathbf m_{\neq k}\in(\Delta^{\op})^{n-1}$.
By $\fS_n$-symmetry of $\partial_n^\square=(\partial_1^\square)^{\mathbin{\square}n}$ (\lk{definition.2.3.13}{Definition\nobreakspace 2.3.13\null }), write $\partial_n^\square$ as the pushout-product of $\partial_{n-1}^\square$ in the transverse coordinates different from $k$ with $\partial_1^\square$ in coordinate~$k$, where $\partial_0^\square$ is $\varnothing\hookrightarrow\ast$ for $n=1$.
Evaluating $\partial_{n-1}^\square$ at $\mathbf m_{\neq k}$ gives the set inclusion $U\hookrightarrow U\amalg K$, where $U=\partial(\Delta^{1,\boxtimes(n-1)})_{\mathbf m_{\neq k}}$ and $K=\Phi_{n-1}^\circ(\mathbf m_{\neq k})$: for $n\geq2$ this holds by the isomorphism $\Delta^{1,\boxtimes(n-1)}/\partial(\Delta^{1,\boxtimes(n-1)})\cong\Phi_{n-1}$ of \lk{section*.147}{Proposition\nobreakspace 2.3.16\null \nobreakspace\textup{{\textup  {(ii)}}\null }}, and for $n=1$ it is $\varnothing\hookrightarrow\ast$.
In $\Fun(\Delta^{\op},\Set)$, the pushout-product $(U\hookrightarrow U\amalg K)\mathbin{\square}(\partial\Delta^1\hookrightarrow\Delta^1)$ is
\[
  (U\times\Delta^1)\amalg(K\times\partial\Delta^1)
  \xrightarrow{\ \id\amalg(\id_K\times\partial_1^\square)\ }
  (U\times\Delta^1)\amalg(K\times\Delta^1),
\]
which is the pushout of $K\times\partial_1^\square$ along the summand inclusion $K\times\partial\Delta^1\hookrightarrow(U\times\Delta^1)\amalg(K\times\partial\Delta^1)$.
Pasting with \lk{lemma.2.3.15}{Lemma\nobreakspace 2.3.15\null } evaluated at $\mathbf m_{\neq k}$ yields the first displayed pushout in $\Fun(\Delta^{\op},\Set)$, and also in $\Fun(\Delta^{\op},\Spa)$ by \lk{lemma.1.1.6}{Lemma\nobreakspace 1.1.6\null } because $K\times\partial_1^\square$ is a degreewise injection.
Tensoring with $E$ and pasting with the defining pushout of $W$ (\lk{notation.2.3.3}{Notation\nobreakspace 2.3.3\null }) yields the second displayed pushout.
\end{proof}

\begin{lemma}[Transverse slices of globe nerves]
\label{lem:cpd-globe-transverse-slices}
For every $n\geq2$ and every $m\geq0$, restricting $N_n\partial c_n\hookrightarrow N_nc_n$ to $m_n=m$ yields a pointwise pushout in $\sSet_{n-1}$ and in $\Fun((\Delta^{\op})^{n-1},\Spa)$,
\[
  (N_nc_n)_{-,m}
  \cong(N_n\partial c_n)_{-,m}
  \mathop{\amalg}_{\{1,\ldots,m\}\times N_{n-1}\partial c_{n-1}}
  \bigl(\{1,\ldots,m\}\times N_{n-1}c_{n-1}\bigr).
\]
These are pointwise pushout presentations whose assembled pushouts form the simplicial object $(N_nc_n)_{-,\bullet}$ under $N_{n-1}\partial c_n$, with operators as follows.
For every morphism $\theta\colon[m']\to[m]$ in $\Delta$, $\theta^*$ is the identity on $(N_n\partial c_n)_{-,m}=N_{n-1}\partial c_n$, and on the $i$-th summand $N_{n-1}c_{n-1}$ ($1\leq i\leq m$) it is
\[
  \theta^*|_{N_{n-1}c_{n-1}^{(i)}}=
  \left\{\begin{equations*}[l'l][t]
    N_{n-1}(\sigma_{n-1}^+), & \text{if }\theta(0)\geq i,\\
    N_{n-1}(\sigma_{n-1}^-), & \text{if }\theta(m')\leq i-1,\\
    \id_{N_{n-1}c_{n-1}}\text{ onto the }j\text{-th summand}, & \text{if }\theta(j-1)<i\leq\theta(j),
  \end{equations*}\right.
\]
where $j\in\{1,\ldots,m'\}$ is unique in the third case.
\end{lemma}
\begin{proof}[prf:cpd-globe-transverse-slices]
Let $n\geq2$ and $m\geq0$.
For every $e\geq1$, every $Y\in\sSet_e$, and every $([m_1],\mathbf m',[m])\in\Delta^{\op}\times(\Delta^{\op})^{e-1}\times\Delta^{\op}$, the levelwise formula of \lk{section*.47}{Lemma\nobreakspace 1.1.19\null \nobreakspace\textup{{\textup  {(ii)}}\null }} gives
\[
  \bigl(\Sigma^\Delta(Y)\bigr)_{m_1,\mathbf m',m}
  \cong\{0,1\}\amalg\coprod_{r=1}^{m_1}Y_{\mathbf m',m}
  =\bigl(\Sigma^\Delta(Y_{-,m})\bigr)_{m_1,\mathbf m'},
\]
naturally in $Y$ and $[m]\in\Delta^{\op}$.
Iterating $n-1$ times shows that evaluating $(\Sigma^\Delta)^{n-1}(X)$ ($X\in\sSet_1$) at $m_n=m$ yields $(\Sigma^\Delta)^{n-1}(X_m)\in\sSet_{n-1}$, naturally in $X\in\sSet_1$ and $[m]\in\Delta^{\op}$.
By \lk{lemma.2.3.15}{Lemma\nobreakspace 2.3.15\null }, we have $(N_n\partial c_n)_{-,m}\cong(\Sigma^\Delta)^{n-1}(\partial\Delta^1_m)$ and $(N_nc_n)_{-,m}\cong(\Sigma^\Delta)^{n-1}(\Delta^1_m)$ naturally in $[m]\in\Delta^{\op}$, with $(N_n\partial c_n)_{-,m}=N_{n-1}\partial c_n$ since $\partial c_n\in\Catn{n-1}$ (\lk{section*.54}{Proposition\nobreakspace 1.1.24\null \nobreakspace\textup{{\textup  {(i)}}\null }}, \lk{section*.71}{Lemma\nobreakspace 1.1.29\null \nobreakspace\textup{{\textup  {(ii)}}\null }}).

In $\Set$, $\Delta^1_m=\partial\Delta^1_m\amalg\{\mathrm{st}_1,\ldots,\mathrm{st}_m\}$ (\lk{section*.46}{Lemma\nobreakspace 1.1.19\null \nobreakspace\textup{{\textup  {(i)}}\null }}) is obtained from $U_0=\partial\Delta^1_m$ by $m$ successive pushouts $U_i=U_{i-1}\amalg_\varnothing\{\mathrm{st}_i\}$ ($1\leq i\leq m$), each attached along $\varnothing\to\partial\Delta^1_m\hookrightarrow U_{i-1}$.
Because $(\Sigma^\Delta)^{n-1}\colon\Set\to\sSet_{n-1}$ preserves pushouts (\lk{lemma.2.3.14}{Lemma\nobreakspace 2.3.14\null }) and satisfies $(\Sigma^\Delta)^{n-1}(\varnothing)\cong N_{n-1}\partial c_{n-1}$ and $(\Sigma^\Delta)^{n-1}(\ast)\cong N_{n-1}c_{n-1}$ (\lk{lemma.2.3.15}{Lemma\nobreakspace 2.3.15\null }), applying $(\Sigma^\Delta)^{n-1}$ successively attaches $m$ copies of $N_{n-1}c_{n-1}$ to $(N_n\partial c_n)_{-,m}$ along the same map $N_{n-1}\partial c_{n-1}\to(N_n\partial c_n)_{-,m}$.
This yields the displayed pushout in $\sSet_{n-1}$, and hence in $\Fun((\Delta^{\op})^{n-1},\Spa)$ by \lk{lemma.1.1.6}{Lemma\nobreakspace 1.1.6\null } because $\{1,\ldots,m\}\times(N_{n-1}\partial c_{n-1}\hookrightarrow N_{n-1}c_{n-1})$ is a degreewise injection.
Finally, \lk{lemma.2.3.15}{Lemma\nobreakspace 2.3.15\null } identifies $N_n\sigma_{n-1}^-$ and $N_n\sigma_{n-1}^+$ with $(\Sigma^\Delta)^{n-1}(\const_0)$ and $(\Sigma^\Delta)^{n-1}(\const_1)$; evaluating at $m_n=m$, where $N_nc_{n-1}$ restricts to $N_{n-1}c_{n-1}$ and $\const_0,\const_1\colon\ast\to\Delta^1_m$ factor through $\partial\Delta^1_m$, identifies $(\Sigma^\Delta)^{n-1}(\const_0\hookrightarrow\partial\Delta^1_m)$ and $(\Sigma^\Delta)^{n-1}(\const_1\hookrightarrow\partial\Delta^1_m)$ with $N_{n-1}(\sigma_{n-1}^-)$ and $N_{n-1}(\sigma_{n-1}^+)$.
Applying $(\Sigma^\Delta)^{n-1}$ to \lk{equation.1.2}{Equation\nobreakspace 1.2\null } (\lk{section*.46}{Lemma\nobreakspace 1.1.19\null \nobreakspace\textup{{\textup  {(i)}}\null }}) yields the stated simplicial action of every $\theta\colon[m']\to[m]$, and the simplicial identities follow by applying the functor $(\Sigma^\Delta)^{n-1}$ to those of $\Delta^1$.
\end{proof}

\begin{lemma}[Edge attachments over necklace-cartesian maps are necklace-cartesian]
\label{lem:cpd-one-dim-attachment}
Let $g\colon V\to V'$ be a necklace-cartesian map of Segal spaces, let $u\colon E\to E'$ be a map of spaces, and let $\phi\colon E\times\partial\Delta^1\to V$ and $\phi'\colon E'\times\partial\Delta^1\to V'$ be maps with a homotopy $h\colon\phi'\circ(u\times\id_{\partial\Delta^1})\simeq g\circ\phi$.
Then the map of pointwise pushouts in $\Fun(\Delta^{\op},\Spa)$ induced by $g$, $u$ and $h$,
\[
  X=V\mathop{\amalg}_{E\times\partial\Delta^1}(E\times\Delta^1)
  \longrightarrow
  V'\mathop{\amalg}_{E'\times\partial\Delta^1}(E'\times\Delta^1)=Y,
\]
is cartesian on necklaces (\lk{definition.2.2.3}{Definition\nobreakspace 2.2.3\null }).
\end{lemma}
\begin{proof}[prf:cpd-one-dim-attachment]
In every simplicial degree $m\geq0$, the map $E\times\partial\Delta^1_m\to E\times\Delta^1_m$ is the inclusion of a summand with complement $\coprod_{r=1}^mE$, and likewise for $E'$ (\lk{section*.46}{Lemma\nobreakspace 1.1.19\null \nobreakspace\textup{{\textup  {(i)}}\null }}).
Hence the pushouts are
\[
  X_m\simeq V_m\amalg\coprod_{r=1}^m E,
  \qquad
  Y_m\simeq V'_m\amalg\coprod_{r=1}^m E',
\]
with $X\to Y$ acting by $g$ on $V$ and by $u$ on each summand $E$, and with $\Delta^{\op}$ acting on the non-boundary simplices of $\Delta^1$ via $\Phi_1$ (\lk{definition.2.3.5}{Definition\nobreakspace 2.3.5\null }, \lk{section*.149}{Lemma\nobreakspace 2.3.17\null \nobreakspace\textup{{\textup  {(i)}}\null }}).

\emph{Step~1: endpoint-preserving maps.}
Let $\alpha\colon[a]\to[b]$ be an endpoint-preserving map in $\Delta$ ($\alpha(0)=0$, $\alpha(a)=b$).
For every $1\leq r\leq b$, we have $\alpha(0)=0<r\leq b=\alpha(a)$, so $\Phi_1(\alpha)$ restricts to a map $\varphi\colon\{1,\ldots,b\}\to\{1,\ldots,a\}$ (the empty map $\varnothing\to\{1,\ldots,a\}$ when $b=0$).
Thus $\alpha^*\colon X_b\to X_a$ sends $V_b$ into $V_a$ via $\alpha^*$ on $V$, and sends the $r$-th summand $E$ identically to the $\varphi(r)$-th summand $E$ (and similarly for $Y$).
Because pullbacks in $\Spa$ distribute over coproducts \cite[{Corollary~7.7.3.23, \href{https://kerodon.net/tag/05V5}{Tag\nobreakspace 05V5}}]{Lur18} and $g$ is cartesian on $\alpha$, we obtain
\[
  Y_b\mathop{\times}_{Y_a}X_a
  \simeq\bigl(V'_b\mathop{\times}_{V'_a}V_a\bigr)
  \amalg\coprod_{t=1}^a\Bigl(\coprod_{r\in\varphi^{-1}(t)}E'\Bigr)\mathop{\times}_{E'}E
  \simeq V_b\amalg\coprod_{r=1}^b E
  \simeq X_b
\]
(for $b=0$, every $\varphi^{-1}(t)$ is empty and $Y_0\times_{Y_a}X_a\simeq V'_0\times_{V'_a}V_a\simeq V_0\simeq X_0$).
Hence the naturality square of $X\to Y$ on $\alpha$ is cartesian.

\emph{Step~2: spine inclusions.}
Let $b\geq0$ and consider the spine inclusion $I[b]\to\Delta^b$; for $b\leq1$ this is the identity and the square is cartesian, so assume $b\geq2$.
We compare the vertical fibres of $X(I[b])\to Y(I[b])$ and $X_b\to Y_b$ over every point of $Y_b\simeq V'_b\amalg\coprod_{r=1}^b E'$.
Over $V'_b$, every spine edge and lift lies in $V\to V'$, reducing to the spine pullback of $g$, which is cartesian because $V$ and $V'$ are Segal spaces.
Now fix $(r,e')\in\{1,\ldots,b\}\times E'\subseteq Y_b$.
Its image in $Y(I[b])$ has $r$-th edge $e'\in E'\subseteq Y_1$ with endpoints $v_\pm'\in V'_0$, edge $q$ equal to $s_0(v_-')$ for $1\leq q<r$, and edge $q$ equal to $s_0(v_+')$ for $r<q\leq b$.
We claim that the map from the fibre of $X(I[b])\to Y(I[b])$ over $(r,e')$ to $\fib_{e'}(u)$ recording the $r$-th edge is an equivalence.
For every lift $e\in\fib_{e'}(u)$, its endpoints $v_\pm\in V_0$ over $v_\pm'$ are fixed.
For each edge $q\neq r$, since $g\colon V\to V'$ is cartesian on $s^0\colon[1]\to[0]$ and $d_0s_0=\id=d_1s_0$, a lift in $V_1$ over $s_0(v_\pm')$ with one prescribed endpoint over $v_\pm'$ is unique up to contractible choice and preserves that endpoint.
By induction on the distance $|q-r|$ outward from $q=r$, the space of lifts of all edges $q\neq r$ compatible with $e$ is contractible.
Hence the fibre of $X(I[b])\to Y(I[b])$ over $(r,e')$ maps equivalently to $\fib_{e'}(u)$, which is also the fibre of $X_b\to Y_b$ over $(r,e')$.
Therefore the square of $X\to Y$ on $I[b]\to\Delta^b$ is cartesian \cite[{Corollary~5.1.6.4, \href{https://kerodon.net/tag/01VE}{Tag\nobreakspace 01VE}}]{Lur18}.

By \lk{lemma.2.2.6}{Lemma\nobreakspace 2.2.6\null }, $X\to Y$ is cartesian on necklaces.
\end{proof}

\begin{construction}[Generator and degree gradings on a pointwise attachment]
\label{con:cpd-attachment-grading}
Assume \lk{hypothesis.2.3.2}{Hypothesis\nobreakspace 2.3.2\null }.
For a pointed finite set $K_+$, we have $K\cong\Map_{\Fin_*}(\langle1\rangle,K_+)\setminus\{+\}$.
The generator map $\mathrm{gen}\colon E\to\mathbb F(E)=\mathbb F(E)(\langle1\rangle)$ (\lk{notation.2.3.4}{Notation\nobreakspace 2.3.4\null }) defines a natural transformation of functors $\Fin_*\to\Spa$,
\[
  E\times\Map_{\Fin_*}(\langle1\rangle,-)\longrightarrow\mathbb F(E),
  \qquad (e,f)\longmapsto\mathbb F(E)(f)(\mathrm{gen}(e)).
\]
Since $\mathbb F(E)(\langle0\rangle)\simeq\ast$, its restriction to $E\times\{+\}\cong E\times\Map_{\Fin_*}(\langle0\rangle,-)$ factors through $0\colon\ast\to\mathbb F(E)$.
Pulling back along $\Phi_n\colon(\Delta^{\op})^n\to\Fin_*$ (\lk{definition.2.3.5}{Definition\nobreakspace 2.3.5\null }, \lk{construction.2.3.6}{Construction\nobreakspace 2.3.6\null }), precomposing with $E$ times the collapse $N_nc_n\to(N_nc_n)/(N_n\partial c_n)\cong\Phi_n$ of \lk{section*.147}{Proposition\nobreakspace 2.3.16\null \nobreakspace\textup{{\textup  {(ii)}}\null }}, and gluing with $0\colon N_nB\to G_{\mathbb F(E)}$ defines natural maps
\[
  N_n^{\mathrm{pw}}(B,\pi)\longrightarrow G_{\mathbb F(E)}\xrightarrow{\ G_{\deg}\ }G_{\N}
\]
(\lk{notation.2.3.3}{Notation\nobreakspace 2.3.3\null }) sending $N_nB$ to $0$.
\end{construction}

\begin{lemma}[Partial Segalifications inherit the attachment grading and zero fibre]
\label{lem:cpd-attachment-grading-factorization}
Under \lk{hypothesis.2.3.2}{Hypothesis\nobreakspace 2.3.2\null }, for every $0\leq k\leq n$ the gradings of \lk{construction.2.3.20}{Construction\nobreakspace 2.3.20\null } factor uniquely up to contractible choice through the unit $N_n^{\mathrm{pw}}(B,\pi)\to\Lseg_k\cdots\Lseg_1N_n^{\mathrm{pw}}(B,\pi)$ to natural gradings
\[
  \Lseg_k\cdots\Lseg_1N_n^{\mathrm{pw}}(B,\pi)\longrightarrow G_{\mathbb F(E)}\xrightarrow{\ G_{\deg}\ }G_{\N},
\]
whose common pullback along $0\colon\ast\to G_{\mathbb F(E)}$ and along $0\colon\ast\to G_{\N}$ is $N_nB$.
\end{lemma}
\begin{proof}[prf:cpd-attachment-grading-factorization]
Write $W=N_n^{\mathrm{pw}}(B,\pi)$.
By \lk{lemma.2.3.8}{Lemma\nobreakspace 2.3.8\null } and \lk{lemma.2.3.9}{Lemma\nobreakspace 2.3.9\null }, $G_{\mathbb F(E)}$ and $G_{\N}$ are reduced complete $n$-fold Segal spaces, and $0\colon\ast\to G_{\mathbb F(E)}$ is cartesian on necklaces in every direction.
Because $G_{\mathbb F(E)}$ and $G_{\N}$ are Segal in every direction, $W\to G_{\mathbb F(E)}\xrightarrow{G_{\deg}}G_{\N}$ factors uniquely up to contractible choice through $\Lseg_k\cdots\Lseg_1W$ for every $0\leq k\leq n$.
By \lk{section*.149}{Lemma\nobreakspace 2.3.17\null \nobreakspace\textup{{\textup  {(i)}}\null }}, $W\times_{G_{\mathbb F(E)}}\ast\simeq N_nB$.
Since $N_nB$ is already Segal in every direction, applying \lk{section*.132}{Lemma\nobreakspace 2.2.9\null \nobreakspace\textup{{\textup  {(ii)}}\null }} inductively across $\Lseg_1,\ldots,\Lseg_k$ gives $(\Lseg_k\cdots\Lseg_1W)\times_{G_{\mathbb F(E)}}\ast\simeq N_nB$.
Because $\deg^{-1}(0)\simeq\ast$ (\lk{notation.2.3.4}{Notation\nobreakspace 2.3.4\null }), the pullback along $0\colon\ast\to G_{\N}$ is also $N_nB$.
\end{proof}

\begin{theorem}[The nerve of a cell attachment]
\label{thm:mol-free-attachments}
Under \lk{hypothesis.2.3.2}{Hypothesis\nobreakspace 2.3.2\null }, the $n$-fold simplicial space $\Lseg_n\cdots\Lseg_1N_n^{\mathrm{pw}}(B,\pi)$ (\lk{notation.2.2.1}{Notation\nobreakspace 2.2.1\null }, \lk{notation.2.3.3}{Notation\nobreakspace 2.3.3\null }) is reduced and complete (\lk{definition.1.1.13}{Definition\nobreakspace 1.1.13\null }), and the comparison map
\[
  \Lseg_n\cdots\Lseg_1N_n^{\mathrm{pw}}(B,\pi)\xrightarrow{\ \simeq\ }N_n\bigl(B[\pi]\bigr)
\]
induced by $N_n^{\mathrm{pw}}(B,\pi)\to N_n(B[\pi])$ is an equivalence.
\end{theorem}
\begin{proof}[prf:mol-free-attachments]
Write $W=N_n^{\mathrm{pw}}(B,\pi)$ and $A=\Lseg_n\cdots\Lseg_1W$.
By \lk{section*.149}{Lemma\nobreakspace 2.3.17\null \nobreakspace\textup{{\textup  {(i)}}\null }} and \lk{proposition.A.5.5}{Proposition\nobreakspace A.5.5\null }, $A$ is the reduced Segal reflection of $W$.
Consider a completeness row $R_\bullet=A_{m_1,\ldots,m_{i-1},\bullet,0,\ldots,0}$ ($1\leq i\leq n$).
If $i<n$, then $G_{\N}$ is terminal on this row (\lk{construction.2.3.6}{Construction\nobreakspace 2.3.6\null }), so \lk{lemma.2.3.21}{Lemma\nobreakspace 2.3.21\null } gives $R_\bullet\simeq(N_nB)_{m_1,\ldots,m_{i-1},\bullet,0,\ldots,0}$, which is complete.
If $i=n$, then \lk{lemma.2.3.21}{Lemma\nobreakspace 2.3.21\null } exhibits a pullback square of simplicial spaces
\[
  \dg{38}{199.05093pt}{26.73605pt}{27.09282pt}
\]
By \lk{lemma.2.3.9}{Lemma\nobreakspace 2.3.9\null }, $(\N^{m_1\cdots m_{n-1}})^\times\simeq(\N^\times)^{m_1\cdots m_{n-1}}\simeq\ast$; hence \lk{lemma.2.3.7}{Lemma\nobreakspace 2.3.7\null } shows that
\[
\Map(\mathrm{N}J,\operatorname{Bar}_\bullet(\N^{m_1\cdots m_{n-1}}))\simeq\ast,
\]
with the base point $0$ inducing an equivalence $\Map(\mathrm{N}J,\ast)\xrightarrow{\simeq}\Map(\mathrm{N}J,\operatorname{Bar}_\bullet(\N^{m_1\cdots m_{n-1}}))$.
Evaluation at $[0]$ and $\Map(\mathrm{N}J,-)$ preserve pullbacks and carry $0$ to an equivalence, so they carry the top map of the square to equivalences.
By naturality of constant diagrams and completeness of $(N_nB)_{m_1,\ldots,m_{n-1},\bullet}$, the constant-diagram map $R_0\to\Map(\mathrm{N}J,R_\bullet)$ is the composite of equivalences
\[
  R_0\xleftarrow{\ \simeq\ }(N_nB)_{m_1,\ldots,m_{n-1},0}
  \xrightarrow{\ \simeq\ }\Map\bigl(\mathrm{N}J,(N_nB)_{m_1,\ldots,m_{n-1},\bullet}\bigr)
  \xrightarrow{\ \simeq\ }\Map(\mathrm{N}J,R_\bullet).
\]
Hence $A$ is a reduced complete $n$-fold Segal space (\lk{proposition.A.3.12}{Proposition\nobreakspace A.3.12\null }).
For every $D\in\Catn{n}$, the unit $W\to A$ induces
\[
  \Map_{\Fun((\Delta^{\op})^n,\Spa)}(A,N_nD)
  \xrightarrow{\ \simeq\ }\Map_{\Fun((\Delta^{\op})^n,\Spa)}(W,N_nD)
  \simeq\Map_{\Catn{n}}\bigl(B[\pi],D\bigr)
\]
(\lk{lemma.2.3.1}{Lemma\nobreakspace 2.3.1\null }).
By Yoneda \cite[{Theorem~8.3.3.13, \href{https://kerodon.net/tag/03NJ}{Tag\nobreakspace 03NJ}}]{Lur18}, the comparison map $A\to N_n(B[\pi])$ is an equivalence.
\end{proof}

\begin{remark}[Comparison with Campion's attachment theorem]
\label{rem:cpd-attachment-no-completion}
Campion states that the incomplete model preserves the corresponding attachment pushout for a torsion-free complex \cite[{Theorem~5.11 (Theorem~B)}]{Cam23c}.
In \lk{theorem.2.3.22}{Theorem\nobreakspace 2.3.22\null } the base and the space of generators are arbitrary, and no completion is needed.
For $k$-atoms with $k\geq1$, \lk{theorem.5.2.12}{Theorem\nobreakspace 5.2.12\null } gives a Segal attachment formula.
\end{remark}

\begin{corollary}[Attaching top cells preserves the $(n-1)$-truncation]
\label{cor:cpd-attachment-truncation}
Under \lk{hypothesis.2.3.2}{Hypothesis\nobreakspace 2.3.2\null }, the pushout leg $\mathrm{in}_B\colon B\to B[\pi]$ induces an equivalence $B_{\leq n-1}\xrightarrow{\simeq}(B[\pi])_{\leq n-1}$.
In particular, if $B\in\Catn{n-1}$, then $\mathrm{in}_B$ is adjoint to an equivalence $B\xrightarrow{\simeq}(B[\pi])_{\leq n-1}$.
\end{corollary}
\begin{proof}[prf:cpd-attachment-truncation]
At $m_n=0$, $G_{\N}$ is terminal (\lk{construction.2.3.6}{Construction\nobreakspace 2.3.6\null }), so \lk{lemma.2.3.21}{Lemma\nobreakspace 2.3.21\null } and \lk{theorem.2.3.22}{Theorem\nobreakspace 2.3.22\null } give $(N_n(B[\pi]))_{-,0}\simeq(N_nB)_{-,0}$.
By \lk{section*.54}{Proposition\nobreakspace 1.1.24\null \nobreakspace\textup{{\textup  {(i)}}\null }}, $\mathrm{in}_B$ induces an equivalence $B_{\leq n-1}\xrightarrow{\simeq}(B[\pi])_{\leq n-1}$.
If $B\in\Catn{n-1}$, then $B\xrightarrow{\simeq}B_{\leq n-1}$ by \lk{section*.72}{Lemma\nobreakspace 1.1.29\null \nobreakspace\textup{{\textup  {(iii)}}\null }}.
\end{proof}

\begin{theorem}[Cell attachment along an inert functor is inert]
\label{thm:cpd-attachment-inert}
Assume \lk{hypothesis.2.3.2}{Hypothesis\nobreakspace 2.3.2\null }, and let $B'\in\Catn{n}$, $E'\in\Spa$, and $\pi'\colon E'\to\Map(\partial c_n,B')$ be a second top-cell attachment.
Given an inert functor $g\colon B\inertto B'$ in $\Catn{n}$, a map $u\colon E\to E'$ in $\Spa$, and a homotopy $\pi'\circ u\simeq\Map(\partial c_n,g)\circ\pi$, the induced functor
\[
  B[\pi]\inertto B'[\pi']
\]
is inert in $\Catn{n}$.
\end{theorem}
\begin{proof}[prf:cpd-attachment-inert]
Write $W=N_n^{\mathrm{pw}}(B,\pi)$ and $W'=N_n^{\mathrm{pw}}(B',\pi')$.
Fix $1\leq k\leq n$ and transverse indices $\mathbf m_{\neq k}\in(\Delta^{\op})^{n-1}$.
If $m_j=0$ for some $j\neq k$, then $W\to W'$ restricts on this row to $N_ng$, which is cartesian on necklaces by \lk{lemma.2.2.8}{Lemma\nobreakspace 2.2.8\null }.
If $m_j\geq1$ for all $j\neq k$, then \lk{section*.150}{Lemma\nobreakspace 2.3.17\null \nobreakspace\textup{{\textup  {(ii)}}\null }} identifies the $k$-th row of $W\to W'$ with the one-dimensional edge attachment over $(N_ng)_{\mathbf m_{\neq k},\bullet}$ along $u\times\id_{\Phi_{n-1}^\circ(\mathbf m_{\neq k})}$, which is cartesian on necklaces by \lk{lemma.2.2.8}{Lemma\nobreakspace 2.2.8\null } and \lk{lemma.2.3.19}{Lemma\nobreakspace 2.3.19\null }.
Propagating along $\Lseg_1,\ldots,\Lseg_n$ via \lk{section*.133}{Lemma\nobreakspace 2.2.9\null \nobreakspace\textup{{\textup  {(iii)}}\null }} and applying \lk{theorem.2.3.22}{Theorem\nobreakspace 2.3.22\null } and \lk{lemma.2.2.8}{Lemma\nobreakspace 2.2.8\null } shows that $B[\pi]\to B'[\pi']$ is inert in $\Catn{n}$.
\end{proof}

\begin{proposition}[Old cells and new generators generate the top cells]
\label{prop:cpd-attachment-generation}
Assume \lk{hypothesis.2.3.2}{Hypothesis\nobreakspace 2.3.2\null }, and let $U\subseteq\Map(c_n,B[\pi])$ be a union of components closed under $\circ_i$ for every $0\leq i<n$.
If $(\mathrm{in}_B)_*\Map(c_n,B)\subseteq U$ and $\gamma_\pi(E)\subseteq U$, then $U=\Map(c_n,B[\pi])$.
When $B\in\Catn{n-1}$, we have $(\mathrm{in}_B)_*\Map(c_n,B)=\walkingid^*\Map(c_{n-1},B[\pi])$.
\end{proposition}
\begin{proof}[prf:cpd-attachment-generation]
For every $\mathbf m=(m_1,\ldots,m_n)\in(\Delta^{\op})^n$, define $D_{\mathbf m}\subseteq(N_n(B[\pi]))_{\mathbf m}$ as the union of components whose consecutive elementary $n$-cells (restrictions along $\prod_{r=1}^n\{a_r-1<a_r\}\to\prod_{r=1}^n[m_r]$) lie in $U$, setting $D_{\mathbf m}=(N_n(B[\pi]))_{\mathbf m}$ whenever $m_i=0$ for some $i$.
We check that $D$ is closed under the simplicial operators in each coordinate $1\leq r\leq n$:
\begin{enumerate}[label=\textup{(\arabic*)}]
  \item
    an inner face composes two adjacent elementary $n$-cells in direction $r-1$, which stays in $U$ because $U$ is closed under $\circ_{r-1}$;
  \item
    an outer face discards an extremal layer of elementary $n$-cells, leaving the remaining elementary $n$-cells in $U$;
  \item
    a degeneracy inserts identities lying in $\walkingid^*\Map(c_{n-1},B[\pi])$, which equals $(\mathrm{in}_B)_*\walkingid^*\Map(c_{n-1},B)\subseteq(\mathrm{in}_B)_*\Map(c_n,B)\subseteq U$ by \lk{corollary.2.3.24}{Corollary\nobreakspace 2.3.24\null }.
\end{enumerate}
Hence the subspace inclusion $j\colon D\hookrightarrow N_n(B[\pi])$ exhibits $D$ as a reduced $n$-fold Segal space.
Because $U$ contains $(\mathrm{in}_B)_*\Map(c_n,B)$ and $\gamma_\pi(E)$, the unit $N_n^{\mathrm{pw}}(B,\pi)\to N_n(B[\pi])$ factors through $j$.
By \lk{theorem.2.3.22}{Theorem\nobreakspace 2.3.22\null } and \lk{proposition.A.5.5}{Proposition\nobreakspace A.5.5\null }, $N_n(B[\pi])$ is the reduced Segal reflection of $N_n^{\mathrm{pw}}(B,\pi)$, so $N_n^{\mathrm{pw}}(B,\pi)\to D$ extends to a section $r\colon N_n(B[\pi])\to D$ of $j$.
Since $j$ is a levelwise monomorphism of spaces (\lk{lemma.1.1.5}{Lemma\nobreakspace 1.1.5\null }), $r$ is an inverse of $j$, so $D=N_n(B[\pi])$.
Evaluating at $1^n$ gives $U=\Map(c_n,B[\pi])$.
When $B\in\Catn{n-1}$, \lk{lemma.1.1.32}{Lemma\nobreakspace 1.1.32\null } and \lk{corollary.2.3.24}{Corollary\nobreakspace 2.3.24\null } identify $(\mathrm{in}_B)_*\Map(c_n,B)=\walkingid^*\Map(c_{n-1},B[\pi])$.
\end{proof}

\section{Generators of a cell attachment}\label{sec:cpd-attachment-generators}

For $B=\Free X$ with $X\in\Cpd_{n-1}$, the new generators of $B[\pi]$ are the degree-one cells of zero boundary excess (\lk{lemma.2.4.21}{Lemma\nobreakspace 2.4.21\null }).
Truncation of free categories agrees with truncation of computads (\lk{corollary.2.4.1}{Corollary\nobreakspace 2.4.1\null }).

\begin{corollary}[Truncation of free categories]
\label{cor:pasting-context-truncation}
For $X\in\Cpd_n$ and $0\leq k\leq n$, there are natural equivalences
\[
  (\Free X)_{\leq k}\simeq\Free(X_{\leq k}),
  \qquad
  \Map(c_k,\Free X)\simeq\Map\bigl(c_k,\Free(X_{\leq k})\bigr),
\]
under which the counit $(\Free X)_{\leq k}\to\Free X$ is identified with $\Free(X_{\leq k}\to X)$, where $X_{\leq k}\to X$ is the counit of \lk{lemma.2.1.7}{Lemma\nobreakspace 2.1.7\null }.
\end{corollary}
\begin{proof}[prf:pasting-context-truncation]
For $n\geq1$, $\Free(X_{\leq n-1}\to X)$ is adjoint to an equivalence $\Free(X_{\leq n-1})\xrightarrow{\simeq}(\Free X)_{\leq n-1}$ by \lk{corollary.2.3.24}{Corollary\nobreakspace 2.3.24\null }.
Iterating down to $k$ yields the first equivalence and the counit identification; the second equivalence follows from \lk{section*.72}{Lemma\nobreakspace 1.1.29\null \nobreakspace\textup{{\textup  {(iii)}}\null }}.
\end{proof}

\begin{definition}[Connective functors]
\label{def:unival-connective}
Let $n\geq0$ and $0\leq i\leq n$.
A functor $u\colon C\to D$ in $\Catn{n}$ is \emph{$i$-connective} if for every $0\leq k\leq i$ the relative globe lifting map
\[
  \Lift_k(u)\colon \Map_{\Catn{n}}(c_k,C)\longrightarrow\Map_{\Catn{n}}(\partial c_k,C)\mathop{\times}_{\Map_{\Catn{n}}(\partial c_k,D)}\Map_{\Catn{n}}(c_k,D)
\]
is surjective on $\pi_0$.
\end{definition}

\begin{definition}[Flagged $(\infty,n)$-categories]
\label{def:unival-flagged-categories}
Let $n\geq0$, and for $0\leq i\leq n$ let $\iota_i\colon\Catn{i}\hookrightarrow\Catn{n}$ be the fully faithful inclusion, with right adjoint $(-)_{\leq i}$, the maximal $(\infty,i)$-subcategory (\lk{section*.54}{Proposition\nobreakspace 1.1.24\null \nobreakspace\textup{{\textup  {(i)}}\null }}).
\begin{enumerate}[label=\textup{(\arabic*)}]
  \item\ilb{item:unival-flagged-categories-higher} The $\infty$-category $\fCatn{n}\hookrightarrow\Fun([n],\Catn{n})$ of \emph{flagged $(\infty,n)$-categories} is the full subcategory spanned by sequences $C_\bullet=(C_0\to C_1\to\cdots\to C_n)$ such that $C_i\in\Catn{i}$ for every $0\leq i\leq n$ and $C_i\to C_j$ is $i$-connective (\lk{definition.2.4.2}{Definition\nobreakspace 2.4.2\null }) for all $0\leq i\leq j\leq n$.
  We write $\ev_i\colon\fCatn{n}\to\Catn{i}$ for evaluation at $i$ ($0\leq i\leq n$).
  \item\ilb{item:unival-flagged-categories-canonical-truncation-flag} For $D\in\Catn{n}$, its \emph{canonical flag} is $D_{\leq\bullet}:=(D_{\leq0}\to D_{\leq1}\to\cdots\to D_{\leq n}=D)$.
\end{enumerate}
\end{definition}

\begin{lemma}[The canonical flag functor]
\label{lem:unival-canonical-flag-functor}
Let $n\geq0$, with $\fCatn{n}$, $\ev_j$ and $D_{\leq\bullet}$ as in \lk{definition.2.4.3}{Definition\nobreakspace 2.4.3\null }.
\begin{enumerate}[label=\textup{(\roman*)}]
  \item\ilb{item:unival-canonical-flag-functor-functor}
    The assignment $D\mapsto D_{\leq\bullet}$ extends to a functor $(-)_{\leq\bullet}\colon\Catn{n}\to\fCatn{n}$ with $\ev_j\circ(-)_{\leq\bullet}\simeq(-)_{\leq j}$ for $0\leq j\leq n$.
  \item\ilb{item:unival-canonical-flag-functor-adjoint}
    The functor $(-)_{\leq\bullet}$ is right adjoint to $\ev_n\colon\fCatn{n}\to\Catn{n}$ with counit $\ev_n\circ(-)_{\leq\bullet}\simeq\id$. In particular, $(-)_{\leq\bullet}$ is fully faithful.
\end{enumerate}
\end{lemma}
\begin{proof}[prf:unival-canonical-flag-functor]
For~\lk{section*.162}{\textup{{\textup  {(i)}}\null }}, under the Segal nerve (\lk{convention.1.1.16}{Convention\nobreakspace 1.1.16\null }), \lk{section*.54}{Proposition\nobreakspace 1.1.24\null \nobreakspace\textup{{\textup  {(i)}}\null }} identifies $\iota_j(-)_{\leq j}$ with restriction along $p_j(m_1,\ldots,m_n)=(m_1,\ldots,m_j,0,\ldots,0)$.
Since $[0]$ is initial in $\Delta^{\op}$, there are unique natural transformations $p_i\Rightarrow p_j$ for $i\leq j$, forming a functor $[n]\to\Fun((\Delta^{\op})^n,(\Delta^{\op})^n)$; precomposition gives a functor $D\mapsto D_{\leq\bullet}$ into $\Fun([n],\Catn{n})$.
It lands in $\fCatn{n}$: for $0\leq k\leq i\leq j$, both $c_k$ and $\partial c_k$ lie in $\Catn{i}$ (\lk{section*.71}{Lemma\nobreakspace 1.1.29\null \nobreakspace\textup{{\textup  {(ii)}}\null }}), so maps from them into $D_{\leq i}$, $D_{\leq j}$ and $D$ agree (\lk{section*.72}{Lemma\nobreakspace 1.1.29\null \nobreakspace\textup{{\textup  {(iii)}}\null }}); hence $\Lift_k(D_{\leq i}\to D_{\leq j})$ is an equivalence, in particular surjective on $\pi_0$ (\lk{definition.2.4.2}{Definition\nobreakspace 2.4.2\null }).

For~\lk{section*.163}{\textup{{\textup  {(ii)}}\null }}, let $C_\bullet\in\fCatn{n}$.
Postcomposition with the counit $D_{\leq\bullet}\to\operatorname{const}D$, whose components are the counits $D_{\leq i}\to D$, induces $\Map(C_\bullet,D_{\leq\bullet})\to\Map(C_\bullet,\operatorname{const}D)$; writing $[r]=[r-1]\amalg_{\{r-1\}}[1]$ and inducting on $r\leq n$, it is an equivalence because each $C_i$ lies in $\Catn{i}$ (\lk{section*.72}{Lemma\nobreakspace 1.1.29\null \nobreakspace\textup{{\textup  {(iii)}}\null }}).
Since $n$ is terminal in $[n]$, $\Map(C_\bullet,\operatorname{const}D)\simeq\Map(C_n,D)$.
These equivalences are natural, so they exhibit $\ev_n\dashv(-)_{\leq\bullet}$ by the dual of \cite[{Corollary~6.2.6.5, \href{https://kerodon.net/tag/02FX}{Tag\nobreakspace 02FX}}]{Lur18}.
The counit $\ev_n(D_{\leq\bullet})=D_{\leq n}=D$ is an equivalence, so the right adjoint $(-)_{\leq\bullet}$ is fully faithful.
\end{proof}

\begin{lemma}[Canonical flags of cell attachments and free computads]
\label{lem:cpd-canonical-flags}
Let $n\geq0$, with $(-)_{\leq\bullet}\colon\Catn{n}\to\fCatn{n}$ as in \lk{lemma.2.4.4}{Lemma\nobreakspace 2.4.4\null }.
\begin{enumerate}[label=\textup{(\roman*)}]
  \item\ilb{item:cpd-canonical-flags-attachment}
    Let $1\leq k\leq n$, let $B\in\Catn{k}$, let $E\in\Spa$, and let $\pi\colon E\to\Map(\partial c_k,B)$, with cell attachment $Q=B[\pi]$ in $\Catn{k}$ (\lk{hypothesis.2.3.2}{Hypothesis\nobreakspace 2.3.2\null } with $k$ in place of $n$).
    Then $(-)_{\leq\bullet}\circ\iota_{k,n}$ carries the attachment square
    \[
      \dg{39}{102.17609pt}{27.58846pt}{27.58846pt}
    \]
    to a pushout square in $\fCatn{n}$.
    It is a pushout levelwise in $\Fun([n],\Catn{n})$: at levels $j<k$ both vertical maps are equivalences, and at levels $j\geq k$ the square is $\iota_{k,n}$ of the attachment square.
  \item\ilb{item:cpd-canonical-flags-free}
    The functor $(-)_{\leq\bullet}\circ\Free\colon\Cpd_n\to\fCatn{n}$ preserves small colimits, and these colimits are computed levelwise in $\Fun([n],\Catn{n})$, with $\ev_j\circ(-)_{\leq\bullet}\circ\Free\simeq\Free\circ(-)_{\leq j}$ for $0\leq j\leq n$.
\end{enumerate}
\end{lemma}
\begin{proof}[prf:cpd-canonical-flags]
Level $j$ of $D_{\leq\bullet}$ is $\iota_j(D_{\leq j})\in\Catn{n}$ (\lk{section*.162}{Lemma\nobreakspace 2.4.4\null \nobreakspace\textup{{\textup  {(i)}}\null }}), and colimits in $\Fun([n],\Catn{n})$ are computed levelwise \cite[{Proposition~7.1.8.2, \href{https://kerodon.net/tag/05QG}{Tag\nobreakspace 05QG}}]{Lur18}.
Since $\fCatn{n}\subseteq\Fun([n],\Catn{n})$ is full and $(-)_{\leq\bullet}$ lands in it, a cocone of canonical flags that is a levelwise colimit is a colimit in $\fCatn{n}$.

For~\lk{section*.165}{\textup{{\textup  {(i)}}\null }}, let $A\in\Catn{k}$.
If $j\geq k$, the unit $\iota_{k,j}A\to(\iota_{k,n}A)_{\leq j}$ is an equivalence (\lk{section*.72}{Lemma\nobreakspace 1.1.29\null \nobreakspace\textup{{\textup  {(iii)}}\null }}, \lk{section*.55}{Proposition\nobreakspace 1.1.24\null \nobreakspace\textup{{\textup  {(ii)}}\null }}), so level $j$ of the square is $\iota_{k,n}$ of the attachment square, a pushout because $\iota_{k,n}$ preserves colimits (\lk{section*.70}{Lemma\nobreakspace 1.1.29\null \nobreakspace\textup{{\textup  {(i)}}\null }}).
If $j<k$, then $(\iota_{k,n}A)_{\leq j}\simeq A_{\leq j}\simeq(A_{\leq k-1})_{\leq j}$, computed in $\Catn{k}$, since right adjoints of composite inclusions compose (\lk{section*.55}{Proposition\nobreakspace 1.1.24\null \nobreakspace\textup{{\textup  {(ii)}}\null }}).
The left vertical map is itself the leg of a cell attachment, to $E\times\partial c_k$ along the adjoint $E\to\Map(\partial c_k,E\times\partial c_k)$ of the identity (\lk{definition.2.1.1}{Definition\nobreakspace 2.1.1\null }).
Hence $(-)_{\leq k-1}$ carries both vertical maps to equivalences (\lk{corollary.2.3.24}{Corollary\nobreakspace 2.3.24\null }), and so does $(-)_{\leq j}$.
A square with two parallel equivalences is a pushout.

For~\lk{section*.166}{\textup{{\textup  {(ii)}}\null }}, \lk{corollary.2.4.1}{Corollary\nobreakspace 2.4.1\null } gives natural equivalences $(\Free X)_{\leq j}\simeq\Free(X_{\leq j})$ in $\Catn{j}$, and \lk{lemma.2.1.7}{Lemma\nobreakspace 2.1.7\null } gives $\iota_j\circ\Free\simeq\Free\circ\mathrm{incl}$.
Hence level $j$ of $(\Free X)_{\leq\bullet}$ is $\iota_j\Free(X_{\leq j})\simeq\Free(\mathrm{incl}(X_{\leq j}))$, naturally in $X$.
The functor $(-)_{\leq j}\colon\Cpd_n\to\Cpd_j$ is left adjoint to $\cosk_j$, $\mathrm{incl}$ is left adjoint to $(-)_{\leq j}$, and $\Free$ preserves small colimits (\lk{lemma.2.1.7}{Lemma\nobreakspace 2.1.7\null }).
Hence each level of $(-)_{\leq\bullet}\circ\Free$ preserves small colimits, and the first paragraph concludes.
\end{proof}

\begin{definition}[Graded simplicial spaces]
\label{def:cpd-graded-simplicial-spaces}
Let $L$ be a finite set, and let $G_{\N^L}^{(1)}\in\Fun(\Delta^{\op},\Spa)$ be the $1$-fold array nerve of $\N^L$ (\lk{construction.2.3.6}{Construction\nobreakspace 2.3.6\null }).
An \emph{$\N^L$-graded simplicial space} is a simplicial space $V\in\Fun(\Delta^{\op},\Spa)$ equipped with a morphism $w\colon V\to G_{\N^L}^{(1)}$.
For every $m\geq0$ and every tuple $\vec\delta=(\vec d_1,\ldots,\vec d_m)\in(\N^L)^m$, write $V_{\vec\delta}=\fib_{\vec\delta}(V_m\to(\N^L)^m)$, with $V_{()}=V_0$ for $m=0$.
\end{definition}

\begin{notation}[Graded necklaces and normalized graded necklaces]
\label{not:pcpd-graded-necklaces}
Let $L$ be a finite set, and let $w\colon V\to G_{\N^L}^{(1)}$ be an $\N^L$-graded simplicial space (\lk{definition.2.4.6}{Definition\nobreakspace 2.4.6\null }).
\begin{enumerate}[label=\textup{(\arabic*)}]
  \item\ilb{item:pcpd-graded-necklaces-fixed-total-degree}
    For a non-zero degree vector $\vec d\in\N^L\setminus\{0\}$, a \emph{graded necklace} of total degree $\vec d$ is a pair $(T,\alpha)$ consisting of a necklace $T=\Delta^{m_1}\vee\cdots\vee\Delta^{m_b}\in\Nec$ (\lk{definition.2.2.2}{Definition\nobreakspace 2.2.2\null }) and a simplicial map $\alpha\colon T\to G_{\N^L}^{(1)}$ whose edge labels $\vec d_{t,i}\in\N^L$ ($1\leq t\leq b$, $1\leq i\leq m_t$) sum to $\sum_{t=1}^b\sum_{i=1}^{m_t}\vec d_{t,i}=\vec d$.
    Write $\cC_{\vec d}$ for the category of graded necklaces of total degree $\vec d$ and necklace maps $f\colon T\to T'$ with $\alpha'\circ f=\alpha$.
    Writing $\vec\delta^{(t)}=(\vec d_{t,1},\ldots,\vec d_{t,m_t})\in(\N^L)^{m_t}$ for the bead tuples of $(T,\alpha)$, define
    \[
      V(T,\alpha):=V_{\vec\delta^{(1)}}\mathop{\times}_{V_0}\cdots\mathop{\times}_{V_0}V_{\vec\delta^{(b)}},
    \]
    and for $(u_-,u_+)\in V_0^2$, write $V(T,\alpha)(u_-,u_+):=\fib_{(u_-,u_+)}(V(T,\alpha)\to V_0\times V_0)$ for the fibre under the outer endpoint map $(0^*,m_b^*)$.
  \item\ilb{item:pcpd-graded-necklaces-normalized}
    For $\vec d\in\N^L\setminus\{0\}$, let $\cJ_{\vec d}\hookrightarrow\cC_{\vec d}$ be the full subcategory of \emph{normalized graded necklaces}: those $(T,\alpha)$ with $T=\Delta^{m_1}\vee\cdots\vee\Delta^{m_b}$ ($b\geq1$, and for every $1\leq t\leq b$, $m_t\geq1$) whose edge labels $\vec d_{t,i}$ are all non-zero.
\end{enumerate}
\end{notation}

\begin{definition}[Degeneracy-invariant graded simplicial spaces]
\label{def:cpd-graded-degeneracy}
Let $L$ be a finite set.
An $\N^L$-graded simplicial space $w\colon V\to G_{\N^L}^{(1)}$ (\lk{definition.2.4.6}{Definition\nobreakspace 2.4.6\null }) is \emph{degeneracy-invariant} if for every $m\geq k\geq0$, every surjection $q\colon[m]\twoheadrightarrow[k]$ in $\Delta$, and every tuple $\vec\delta\in(\N^L\setminus\{0\})^k$, the degeneracy map
\begin{equation}\label{eq:cpd-graded-degeneracy}
  q^*\colon V_{\vec\delta}\xrightarrow{\ \simeq\ }V_{q^*\vec\delta}
\end{equation}
is an equivalence, where $q^*\vec\delta\in(\N^L)^m$ inserts~$0$ on every edge collapsed by $q$ (with $s_0^m\colon V_0\xrightarrow{\simeq}V_{(0,\ldots,0)}$ at $k=0$).
\end{definition}

\begin{lemma}[Functors on the category of elements of a set-valued functor]
\label{lem:cpd-slice-elements}
Let $D$ be a small ordinary category, let $F\colon D\to\Set\hookrightarrow\Spa$ be a set-valued functor (regarded as a diagram in $\Fun(\mathrm{N}(D),\Spa)$), and let $p\colon\operatorname{El}(F)\to D$ be its category of elements: objects are pairs $(d,x)$ with $d\in D$ and $x\in F(d)$, morphisms $(d,x)\to(d',x')$ are morphisms $f\colon d\to d'$ in $D$ satisfying $F(f)(x)=x'$, and $p(d,x)=d$.
Write $p_!\dashv p^*\colon\Fun(\mathrm{N}(D),\Spa)\to\Fun(\mathrm{N}(\operatorname{El}(F)),\Spa)$ for left Kan extension and restriction along $\mathrm{N}(p)$.
\begin{enumerate}[label=\textup{(\roman*)}]
  \item\ilb{item:cpd-slice-elements-kan}
    For every $V\in\Fun(\mathrm{N}(\operatorname{El}(F)),\Spa)$ and every $d\in D$, the inclusion of the discrete fibre $F(d)\hookrightarrow\operatorname{El}(F)_{/d}$, $x\mapsto((d,x),\id_d)$, induces a natural equivalence
    \[
      \coprod_{x\in F(d)}V(d,x)\xrightarrow{\ \simeq\ }(p_!V)(d).
    \]
    In particular, there is a canonical equivalence $\theta\colon p_!(\const_\ast)\xrightarrow{\simeq}F$ in $\Fun(\mathrm{N}(D),\Spa)$ under which the adjunction unit $\eta\colon\const_\ast\to p^*p_!(\const_\ast)\xrightarrow{p^*\theta}p^*F$ evaluates at $(d,x)\in\operatorname{El}(F)$ to the point $x\in F(d)$.
  \item\ilb{item:cpd-slice-elements-equiv}
    Lifting $p_!$ along $\Fun(\mathrm{N}(\operatorname{El}(F)),\Spa)\simeq\Fun(\mathrm{N}(\operatorname{El}(F)),\Spa)_{/\const_\ast}$ and composing with $\theta_*$ yields an adjoint equivalence of $\infty$-categories
    \[
      \widetilde p_!\colon\Fun\bigl(\mathrm{N}(\operatorname{El}(F)),\Spa\bigr)
      \;\rightleftarrows\;
      \Fun\bigl(\mathrm{N}(D),\Spa\bigr)_{/F}\colon\widetilde p^*,
    \]
    where $\widetilde p^*(u\colon W\to F)=\const_\ast\times_{p^*F}p^*W$ (pulled back along $\eta$) satisfies
    \[
      \widetilde p^*(W\to F)(d,x)\;\simeq\;\fib_x\bigl(W(d)\longrightarrow F(d)\bigr)
    \]
    naturally in $(d,x)\in\operatorname{El}(F)$ and $(W\to F)\in\Fun(\mathrm{N}(D),\Spa)_{/F}$.
\end{enumerate}
\end{lemma}
\begin{proof}[prf:cpd-slice-elements]
Write $E=\operatorname{El}(F)$ and omit $\mathrm{N}(-)$ from nerves of ordinary categories.

\emph{Assertion~\lk{section*.170}{\textup{{\textup  {(i)}}\null }}.}
A $k$-simplex of $E$ is a $k$-simplex $d_0\to\cdots\to d_k$ of $D$ together with a label $x_0\in F(d_0)$, the other labels being forced.
Every horn $\Lambda^k_j\subseteq\Delta^k$ with $0\leq j<k$ contains the vertex~$0$, so $p$ has unique lifts against it: $p$ is a left fibration with discrete fibre $F(d)$ over $d\in D$, hence a cocartesian fibration (dual of \cite[{Proposition~5.1.4.15, \href{https://kerodon.net/tag/01UM}{Tag\nobreakspace 01UM}}]{Lur18}).
Every edge of $D$ is $\id_D$-cocartesian \cite[{Example~5.1.1.5, \href{https://kerodon.net/tag/01T9}{Tag\nobreakspace 01T9}}]{Lur18}.
Let $C$ be the category containing $E$ and $D$ as disjoint full subcategories, with $C(e,d)=D(p(e),d)$ and $C(d,e)=\varnothing$ for $e\in E$ and $d\in D$.
The left Kan extension of $V$ along $E\hookrightarrow C$ exists because $E$ and $D$ are small \cite[{Proposition~7.3.5.1, \href{https://kerodon.net/tag/0300}{Tag\nobreakspace 0300}}]{Lur18}.
Its restriction to $D$ is $p_!V$, and the arrows $e\to p(e)$ over identities induce the unit of $p_!\dashv p^*$ (\cite[{Corollary~7.3.2.14, \href{https://kerodon.net/tag/03U3}{Tag\nobreakspace 03U3}}]{Lur18}, \cite[{Corollary~7.3.6.3, \href{https://kerodon.net/tag/030B}{Tag\nobreakspace 030B}}]{Lur18}).
Applying \cite[{Proposition~7.3.4.1, \href{https://kerodon.net/tag/02ZM}{Tag\nobreakspace 02ZM}}]{Lur18} to $p$ over $\id_D$, the unit components $V(d,x)\to(p_!V)(d)$, $x\in F(d)$, exhibit $(p_!V)(d)$ as the colimit of $V$ over the fibre $F(d)$, naturally in $V$.
These components are the colimit legs at $((d,x),\id_d)\in E_{/d}$, which gives the asserted equivalence.

The tautological natural transformation $\const_{\{\ast\}}\Rightarrow F\circ p$ in $\Fun(E,\Set)$, with component $x\in F(d)$ at $(d,x)$, gives $\eta\colon\const_\ast\to p^*F$ in $\Fun(E,\Spa)$.
Let $\theta\colon p_!(\const_\ast)\to F$ be its adjoint transpose, so that $\eta$ is the unit followed by $p^*\theta$.
At $d\in D$, composing $\theta_d$ with the unit component at $(d,x)$, which is the $x$-th inclusion $\ast\to\coprod_{y\in F(d)}\ast\simeq(p_!\const_\ast)(d)$, gives $\eta_{(d,x)}=x$.
Hence $\theta_d$ is the canonical bijection for every $d$, and $\theta$ is an equivalence.

\emph{Assertion~\lk{section*.171}{\textup{{\textup  {(ii)}}\null }}.}
Since $\const_\ast$ is final in $\Fun(E,\Spa)$, the projection $\Fun(E,\Spa)_{/\const_\ast}\to\Fun(E,\Spa)$ is a trivial fibration (\cite[{Definition~4.7.3.1, \href{https://kerodon.net/tag/02H7}{Tag\nobreakspace 02H7}}]{Lur18}, \cite[{Corollary~4.7.3.12, \href{https://kerodon.net/tag/06R2}{Tag\nobreakspace 06R2}}]{Lur18}).
Because $\Fun(E,\Spa)$ admits pullbacks, \cite[{Proposition~5.2.5.1}]{Lur09} applied to $p_!\dashv p^*$ at $\const_\ast$ shows that $V\mapsto(p_!V\to p_!\const_\ast)$ has right adjoint $(W\to p_!\const_\ast)\mapsto\const_\ast\times_{p^*p_!\const_\ast}p^*W$, pulled back along the unit.
Composing with the equivalence $\theta_*\colon\Fun(D,\Spa)_{/p_!\const_\ast}\xrightarrow{\simeq}\Fun(D,\Spa)_{/F}$ yields $\widetilde p_!\dashv\widetilde p^*$ with $\widetilde p^*(W\to F)=\const_\ast\times_{p^*F}p^*W$ pulled back along $\eta$.
Limits in functor categories are computed pointwise (dual of \cite[{Proposition~7.1.8.2, \href{https://kerodon.net/tag/05QG}{Tag\nobreakspace 05QG}}]{Lur18}), so $\widetilde p^*(W\to F)(d,x)\simeq\fib_x(W(d)\to F(d))$.
By~\lk{section*.170}{\textup{{\textup  {(i)}}\null }}, the unit at $(d,x)\in E$ and the counit at $d\in D$ are the canonical maps
\[
  V(d,x)\longrightarrow\fib_x\Bigl(\coprod_{y\in F(d)}V(d,y)\longrightarrow\coprod_{y\in F(d)}\ast\Bigr),
  \qquad
  \coprod_{x\in F(d)}\fib_x\bigl(W(d)\longrightarrow F(d)\bigr)\longrightarrow W(d),
\]
which are equivalences by universality of colimits in $\Spa$ \cite[{Corollary~7.7.3.23, \href{https://kerodon.net/tag/05V5}{Tag\nobreakspace 05V5}}]{Lur18}, since $F(d)$ is discrete.
Equivalences in functor categories are detected pointwise, and the right fibration $\Fun(D,\Spa)_{/F}\to\Fun(D,\Spa)$ reflects equivalences (\cite[{Proposition~4.3.6.1, \href{https://kerodon.net/tag/018F}{Tag\nobreakspace 018F}}]{Lur18}, \cite[{Proposition~4.4.2.11, \href{https://kerodon.net/tag/019K}{Tag\nobreakspace 019K}}]{Lur18}); hence $\widetilde p_!\dashv\widetilde p^*$ is an adjoint equivalence.
\end{proof}

\begin{lemma}[Normalized graded-necklace colimit of a degeneracy-invariant simplicial space]
\label{lem:cpd-graded-necklace-normalization}
Let $L$ be a finite set, let $\vec d\in\N^L\setminus\{0\}$, let $M\in\CMon(\Spa)$, and let $\rho\colon M\to\N^L$ be a morphism in $\CMon(\Spa)$ with $M_{\vec d}=\fib_{\vec d}(\rho\colon M\to\N^L)$.
Let $V\to G_M^{(1)}$ be a morphism in $\Fun(\Delta^{\op},\Spa)$ whose composite $w\colon V\to G_M^{(1)}\xrightarrow{G_\rho^{(1)}}G_{\N^L}^{(1)}$ is degeneracy-invariant (\lk{definition.2.4.8}{Definition\nobreakspace 2.4.8\null }), with $\iota\colon\cJ_{\vec d}\hookrightarrow\cC_{\vec d}$ as in \lk{notation.2.4.7}{Notation\nobreakspace 2.4.7\null }.
\begin{enumerate}[label=\textup{(\alph*)}]
  \item\ilb{item:cpd-graded-necklace-normalization-adj}
    Contracting all zero-labelled edges of each bead and omitting zero-labelled beads defines a left adjoint $\nu\colon\cC_{\vec d}\to\cJ_{\vec d}$ to $\iota$ satisfying $\nu\circ\iota=\id_{\cJ_{\vec d}}$, with unit $\eta\colon\id_{\cC_{\vec d}}\Rightarrow\iota\circ\nu$ satisfying $\eta_{\iota(J)}=\id_{\iota(J)}$ for every $J\in\cJ_{\vec d}$.
    Moreover, $\eta^*$ induces an equivalence
    \[
      (\nu^{\op})^*\bigl(V|_{\cJ_{\vec d}^{\op}}\bigr)
      \xrightarrow{\ \simeq\ }
      V(-,-)
      \qquad\textnormal{in }\Fun\bigl(\cC_{\vec d}^{\op},\,\Spa_{/(V_0^2\times M_{\vec d})}\bigr)
    \]
    restricting to the identity along $\iota^{\op}$.
  \item\ilb{item:cpd-graded-necklace-normalization-colimit}
    The canonical cocone map into the degree-$\vec d$ fibre $(\Lseg V)_{1,\vec d}=\fib_{\vec d}((\Lseg V)_1\to\N^L)$ is a natural equivalence in $\Spa_{/(V_0^2\times M_{\vec d})}$,
    \[
      \colim_{(T,\alpha)\in\cJ_{\vec d}^{\op}}V(T,\alpha)
      \xrightarrow{\ \simeq\ }
      (\Lseg V)_{1,\vec d}.
    \]
    In particular, for every $(u_-,u_+)\in V_0^2$, taking fibres yields a natural equivalence over $M_{\vec d}$,
    \[
      \colim_{(T,\alpha)\in\cJ_{\vec d}^{\op}}V(T,\alpha)(u_-,u_+)
      \xrightarrow{\ \simeq\ }
      (\Lseg V)_{1,\vec d}(u_-,u_+).
    \]
  \item\ilb{item:cpd-graded-necklace-normalization-unit}
    When $\vec d=\mathbf e_s$ ($s\in L$), the category $\cJ_{\mathbf e_s}$ consists of the single object $(\Delta^1,\mathbf e_s)$ and its identity morphism, and the Segalification unit induces an equivalence
    \[
      V_{1,\mathbf e_s}\xrightarrow{\ \simeq\ }(\Lseg V)_{1,\mathbf e_s}
      \qquad\textnormal{in }\Spa_{/(V_0^2\times M_{\mathbf e_s})}.
    \]
\end{enumerate}
\end{lemma}
\begin{proof}[prf:cpd-graded-necklace-normalization]
\emph{Assertion~\lk{section*.173}{\textup{{\textup  {(a)}}\null }}.}
Given $(T,\alpha)\in\cC_{\vec d}$ with $T=\Delta^{m_1}\vee\cdots\vee\Delta^{m_b}$, contract all zero-labelled edges of each bead $\Delta^{m_t}$ via the unique surjection $q_t\colon[m_t]\twoheadrightarrow[k_t]$ ($k_t\geq0$) and omit every bead with $k_t=0$.
Because $\vec d\neq0$, at least one bead has $k_t\geq1$, so this defines an object $\nu(T,\alpha)\in\cJ_{\vec d}$ and a surjective morphism $\eta_{(T,\alpha)}\colon(T,\alpha)\to\iota(\nu(T,\alpha))$ in $\cC_{\vec d}$.
If $(T',\alpha')\in\cJ_{\vec d}$, then the label of every nondegenerate edge of $T'$ is a nonempty sum of nonzero vectors in $\N^L$, hence nonzero.
Every morphism $(T,\alpha)\to\iota(T',\alpha')$ therefore collapses the zero-labelled edges of $T$ and factors uniquely through $\eta_{(T,\alpha)}$.
This yields $\nu\dashv\iota$ with $\nu\circ\iota=\id_{\cJ_{\vec d}}$ and $\eta_{\iota(J)}=\id_{\iota(J)}$.

The unit $T\to\Lseg(T)=\Delta^{v(T)}$ is a Segal equivalence, natural in $T\in\Nec$ \cite[{Lemma~1.12}]{BS25}.
For $A\in\CMon(\Spa)$, the simplicial space $G_A^{(1)}=\operatorname{Bar}_\bullet(A)$ is Segal, so restriction along this unit is an equivalence.
With the unique endpoint-preserving map $j_T\colon\Delta^1\to\Lseg(T)$, it defines the map
\[
  \mu_T^A\colon G_A^{(1)}(T)
  \xleftarrow{\ \simeq\ }G_A^{(1)}(\Lseg(T))
  \xrightarrow{\ j_T^*\ }G_A^{(1)}(\Delta^1)\simeq A,
\]
which is natural in $T$ and $A$ and multiplies the edge labels (\lk{construction.2.3.6}{Construction\nobreakspace 2.3.6\null }).
In particular, $\mu_T^{\N^L}(\alpha)=\vec d$ for every $(T,\alpha)\in\cC_{\vec d}$, and
\[
  \rho\circ\mu_T^M\simeq\mu_T^{\N^L}\circ G_\rho^{(1)}(T)\colon G_M^{(1)}(T)\longrightarrow\N^L.
\]
Hence the outer endpoints and $\mu_T^M$ define a map $V(T,\alpha)\to V_0^2\times M_{\vec d}$, natural over $\cC_{\vec d}^{\op}$.
Let $(T,\alpha)\in\cC_{\vec d}$, and let $\vec\delta'^{(t)}$ be the tuple of nonzero entries of $\vec\delta^{(t)}$, so that $q_t^*\vec\delta'^{(t)}=\vec\delta^{(t)}$.
For each bead $\Delta^{m_t}$, the surjection $q_t\colon[m_t]\twoheadrightarrow[k_t]$ induces an equivalence $V_{\vec\delta'^{(t)}}\xrightarrow{\simeq}V_{\vec\delta^{(t)}}$ by \lk{equation.2.2}{Equation\nobreakspace 2.2\null } (with $s_0^{m_t}\colon V_0\xrightarrow{\simeq}V_{(0,\ldots,0)}$ over the diagonal of $V_0^2$ and $0\in M$ when $k_t=0$).
Taking iterated fibre products over $V_0$ shows that $\eta_{(T,\alpha)}^*\colon V(\nu(T,\alpha))\xrightarrow{\simeq}V(T,\alpha)$ is an equivalence in $\Spa_{/(V_0^2\times M_{\vec d})}$.
Thus $\eta^*$ defines the asserted equivalence $(\nu^{\op})^*(V|_{\cJ_{\vec d}^{\op}})\xrightarrow{\simeq}V(-,-)$ restricting to the identity along $\iota^{\op}$.

\emph{Assertion~\lk{section*.174}{\textup{{\textup  {(b)}}\null }}.}
Because $G_M^{(1)}$ and $G_{\N^L}^{(1)}$ are Segal spaces, $V\to G_M^{(1)}\to G_{\N^L}^{(1)}$ factors uniquely up to contractible choice through $V\to\Lseg V$.
For $G_M^{(1)}$, the colimit leg $G_M^{(1)}(T)\to M$ of \lk{proposition.2.2.4}{Proposition\nobreakspace 2.2.4\null } is $\mu_T^M$: at $T=\Delta^m$ it is the long-edge map, and the legs are natural along $T\to\Lseg(T)$.
By the one-dimensional necklace formula (\lk{proposition.2.2.4}{Proposition\nobreakspace 2.2.4\null }), creation of colimits in slice categories (\cite[{Proposition~7.1.4.26, \href{https://kerodon.net/tag/02KB}{Tag\nobreakspace 02KB}}]{Lur18}, \cite[{Corollary~7.1.4.27, \href{https://kerodon.net/tag/02KC}{Tag\nobreakspace 02KC}}]{Lur18}), and universality of colimits in $\Spa$ (\cite[{Corollary~7.7.3.23, \href{https://kerodon.net/tag/05V5}{Tag\nobreakspace 05V5}}]{Lur18}), taking the fibre over $\vec d\in\N^L$ yields
\[
  (\Lseg V)_{1,\vec d}
  \;\simeq\;
  \colim_{T\in\Nec^{\op}}\fib_{\vec d}\bigl(V(T)\longrightarrow\N^L\bigr)
  \qquad\textnormal{in }\Spa_{/(V_0^2\times M_{\vec d})}.
\]
Applying \lk{lemma.2.4.9}{Lemma\nobreakspace 2.4.9\null } to $D=\Nec^{\op}$ and $F(T)=G_{\N^L}^{(1)}(T)_{\vec d}$ (whose category of elements is $p\colon\cC_{\vec d}^{\op}\to\Nec^{\op}$) identifies $\fib_{\vec d}(V(T)\to\N^L)$ naturally in $T\in\Nec^{\op}$ with $(p_!V(-,-))(T)$ over $V_0^2\times M_{\vec d}$, whence
\[
  \colim_{(T,\alpha)\in\cC_{\vec d}^{\op}}V(T,\alpha)
  \;\simeq\;
  \colim_{T\in\Nec^{\op}}(p_!V(-,-))(T)
  \;\xrightarrow{\ \simeq\ }\;
  (\Lseg V)_{1,\vec d}
  \qquad\textnormal{in }\Spa_{/(V_0^2\times M_{\vec d})}.
\]
From~\lk{section*.173}{\textup{{\textup  {(a)}}\null }}, $\iota^{\op}\dashv\nu^{\op}$, so for every $J\in\cJ_{\vec d}^{\op}$ the comma category $(\nu^{\op})_{J/}$ has initial object $(\iota^{\op}(J),\id_J)$; hence $\nu^{\op}$ is cofinal by Quillen's Theorem~A (\lk{section*.3052}{Proposition\nobreakspace A.1.3\null \nobreakspace\textup{{\textup  {(i)}}\null }}).
In the zigzag in $\Spa_{/(V_0^2\times M_{\vec d})}$,
\[
  \colim_{\cJ_{\vec d}^{\op}}V|_{\cJ_{\vec d}^{\op}}
  \xrightarrow{\ \iota^{\op}\ }
  \colim_{\cC_{\vec d}^{\op}}V(-,-)
  \xleftarrow{\ \eta^*\ }
  \colim_{\cC_{\vec d}^{\op}}(\nu^{\op})^*\bigl(V|_{\cJ_{\vec d}^{\op}}\bigr)
  \xrightarrow{\ \simeq\ }
  \colim_{\cJ_{\vec d}^{\op}}V|_{\cJ_{\vec d}^{\op}},
\]
the middle and right arrows are equivalences by~\lk{section*.173}{\textup{{\textup  {(a)}}\null }} and cofinality of $\nu^{\op}$, and inverting $\eta^*$ yields the identity on $\colim_{\cJ_{\vec d}^{\op}}V|_{\cJ_{\vec d}^{\op}}$ (since $\nu\circ\iota=\id$ and $\eta_{\iota(J)}=\id$).
By two-out-of-three, the left arrow is an equivalence; composing with $\colim_{\cC_{\vec d}^{\op}}V(-,-)\xrightarrow{\simeq}(\Lseg V)_{1,\vec d}$ gives the first equivalence of~\lk{section*.174}{\textup{{\textup  {(b)}}\null }}.
Passing to fibres over $(u_-,u_+)\in V_0^2$ commutes with colimits by universality of colimits in $\Spa$ \cite[{Corollary~7.7.3.23, \href{https://kerodon.net/tag/05V5}{Tag\nobreakspace 05V5}}]{Lur18}.

\emph{Assertion~\lk{section*.175}{\textup{{\textup  {(c)}}\null }}.}
For $\vec d=\mathbf e_s$, every object $(T,\alpha)\in\cJ_{\mathbf e_s}$ has nonzero edge labels in $\N^L$ summing to $\mathbf e_s$, forcing $T=\Delta^1$ with unique label $\mathbf e_s$; since $\operatorname{End}_{\Nec}(\Delta^1)=\{\id_{\Delta^1}\}$, $\cJ_{\mathbf e_s}=\{(\Delta^1,\mathbf e_s)\}$.
Hence~\lk{section*.174}{\textup{{\textup  {(b)}}\null }} evaluates to the Segalification unit $V_{1,\mathbf e_s}=V(\Delta^1,\mathbf e_s)\xrightarrow{\simeq}(\Lseg V)_{1,\mathbf e_s}$ in $\Spa_{/(V_0^2\times M_{\mathbf e_s})}$.
\end{proof}

\begin{notation}[Expanded lower attachments]
\label{not:cpd-expanded-attachment}
Assume \lk{hypothesis.2.3.2}{Hypothesis\nobreakspace 2.3.2\null } in dimension $d\geq2$ with $B\in\Catn{d-1}$.
Let $\jmath_d\colon\partial c_{d-1}\hookrightarrow\partial c_d$ be the inclusion of the common boundary of the two hemispheres ($\jmath_d=\sigma_{d-1}^-|_{\partial c_{d-1}}=\sigma_{d-1}^+|_{\partial c_{d-1}}$), and let $\jmath_d^*\colon\Map(\partial c_d,B)\to\Map(\partial c_{d-1},B)$ be restriction along $\jmath_d$.
For every $m\geq0$, set $B^{(m)}=B[\beta_m]\in\Catn{d-1}$ for the composite
\[
  \beta_m\colon E\times\{1,\ldots,m\}\xrightarrow{\ \pr_1\ }E\xrightarrow{\ \pi\ }\Map(\partial c_d,B)\xrightarrow{\ \jmath_d^*\ }\Map(\partial c_{d-1},B).
\]
\end{notation}

\begin{lemma}[Transverse slices of attachments are attachments]
\label{lem:cpd-attachment-transverse-slices}
In the setting of \lk{notation.2.4.11}{Notation\nobreakspace 2.4.11\null }, put $P=\Lseg_{d-1}\cdots\Lseg_1N_d^{\mathrm{pw}}(B,\pi)$ and $V_\bullet=P_{1^{d-1},\bullet}$.
For every $m\geq0$, there are equivalences
\[
  P_{-,m}\simeq N_{d-1}\bigl(B^{(m)}\bigr),
  \qquad V_m\simeq\Map\bigl(c_{d-1},B^{(m)}\bigr),
\]
natural in $[m]\in\Delta^{\op}$, with simplicial action given by \lk{lemma.2.3.18}{Lemma\nobreakspace 2.3.18\null }.
\end{lemma}
\begin{proof}[prf:cpd-attachment-transverse-slices]
Write $W=N_d^{\mathrm{pw}}(B,\pi)$ and fix $m\geq0$.
Because $B,\partial c_d\in\Catn{d-1}$, we have $(N_dB)_{-,m}=N_{d-1}B$ and $(N_d\partial c_d)_{-,m}=N_{d-1}\partial c_d$ (\lk{section*.54}{Proposition\nobreakspace 1.1.24\null \nobreakspace\textup{{\textup  {(i)}}\null }}, \lk{section*.71}{Lemma\nobreakspace 1.1.29\null \nobreakspace\textup{{\textup  {(ii)}}\null }}).
Tensoring the pushout of \lk{lemma.2.3.18}{Lemma\nobreakspace 2.3.18\null } with $E$ and pasting with the defining pushout of $W$ (\lk{notation.2.3.3}{Notation\nobreakspace 2.3.3\null }) cancels $E\times(N_d\partial c_d)_{-,m}$.
For $1\leq i\leq m$, the $i$-th summand $E\times N_{d-1}c_{d-1}$ is attached to $N_{d-1}B$ along $E\times N_{d-1}\partial c_{d-1}\xrightarrow{\id_E\times N_{d-1}\jmath_d}E\times N_{d-1}\partial c_d\to N_{d-1}B$, which is adjoint to $\beta_m(-,i)$.
This identifies $W_{-,m}$ with $N_{d-1}^{\mathrm{pw}}(B,\beta_m)$ (\lk{notation.2.3.3}{Notation\nobreakspace 2.3.3\null }), naturally in $[m]\in\Delta^{\op}$.
Since $\Lseg_1,\ldots,\Lseg_{d-1}$ act pointwise in coordinate~$d$, \lk{theorem.2.3.22}{Theorem\nobreakspace 2.3.22\null } gives $P_{-,m}\simeq N_{d-1}(B^{(m)})$, and evaluating at $1^{d-1}$ yields $V_m=P_{1^{d-1},m}\simeq\Map(c_{d-1},B^{(m)})$, naturally in $[m]\in\Delta^{\op}$, with simplicial action given by \lk{lemma.2.3.18}{Lemma\nobreakspace 2.3.18\null }.
\end{proof}

\begin{theorem}[Last-row structure of a free cell attachment]
\label{thm:cpd-attachment-last-row}
Let $d\geq1$, let $B\in\Catn{d}$, let $E\in\Spa$, and let $\pi\colon E\to\Map(\partial c_d,B)$, with free $d$-cell attachment $B[\pi]\in\Catn{d}$ (\lk{hypothesis.2.3.2}{Hypothesis\nobreakspace 2.3.2\null }).
\begin{enumerate}[label=\textup{(\alph*)}]
  \item\ilb{item:cpd-attachment-last-row-label-change}
    There is a canonical grading functor $g_\pi\colon B[\pi]\to\Bdeloop{d}\mathbb F(E)$ in $\Catn{d}$ (\lk{definition.2.3.10}{Definition\nobreakspace 2.3.10\null }, \lk{notation.2.3.4}{Notation\nobreakspace 2.3.4\null }), natural in $(B,E,\pi)$, such that for every map of spaces $u\colon E'\to E$ with pulled-back attaching map $\pi'=\pi\circ u$, the naturality square
    \[
      \dg{40}{131.91367pt}{29.79976pt}{34.22191pt}
    \]
    is cartesian in $\Catn{d}$.
    In particular:
    \begin{enumerate}[label=\textup{(\arabic*)}]
      \item taking $E'=\varnothing$ identifies the degree-$0$ fibre of $g_\pi$ over $0\colon\ast\to\Bdeloop{d}\mathbb F(E)$ with $B$, and hence $\Map(c_d,B[\pi])_{\deg=0}\simeq\Map(c_d,B)$;
      \item taking the points $u=e\colon\ast\to E$ yields a natural equivalence over $E$,
      \[
        \Map\bigl(c_d,B[\pi]\bigr)_{\deg=1}
        \;\simeq\;
        \int_{e\in E}\Map\bigl(c_d,B[\pi(e)]\bigr)_{\deg=1},
      \]
      which is also over $\Map(c_d,B)$ when a retraction $B[\pi]\to B$ of $B\to B[\pi]$ is given.
    \end{enumerate}
  \item\ilb{item:cpd-attachment-last-row-rows}
    Suppose now that $B\in\Catn{d-1}\hookrightarrow\Catn{d}$ (with $\Catn{0}=\Spa$ for $d=1$), and for each $m\geq0$ let $B^{(m)}=B[\beta_m]\in\Catn{d-1}$ be the expanded attachment of \lk{notation.2.4.11}{Notation\nobreakspace 2.4.11\null } (and $B^{(m)}=B\amalg(E\times\{1,\ldots,m\})$ when $d=1$).
    Write $\gamma_m\colon E\times\{1,\ldots,m\}\to\Map(c_{d-1},B^{(m)})$ for its attached-generator map, which is $\gamma_{\beta_m}$ for $d\geq2$ (\lk{definition.2.1.1}{Definition\nobreakspace 2.1.1\null }) and the summand inclusion for $d=1$.
    Then:
    \begin{enumerate}[label=\textup{(\arabic*)}]
      \item The objects $B^{(m)}$ assemble into a simplicial $(d-1)$-category $B^{(\bullet)}\in\Fun(\Delta^{\op},\Catn{d-1})$, natural in $(B,E,\pi)$, equipped with a natural grading $B^{(\bullet)}\to\Bdeloop{d-1}(\mathbb F(E)^{\bullet})$ in $\Fun(\Delta^{\op},\Catn{d-1})$ (over $\Bdeloop{d-1}$ applied levelwise to $G_{\mathbb F(E)}^{(1)}$).
      For every $\theta\colon[m']\to[m]$ in $\Delta$, the functor $\theta^*\colon B^{(m)}\to B^{(m')}$ fixes $B$ and satisfies
      \[
        \theta^*\gamma_m(e,i)\simeq
        \left\{\begin{equations*}[l'l][t]
          \pi(e)\circ\sigma_{d-1}^+, & \text{if }i\leq\theta(0),\\
          \pi(e)\circ\sigma_{d-1}^-, & \text{if }i>\theta(m'),\\
          \gamma_{m'}(e,j), & \text{if }\theta(j-1)<i\leq\theta(j),
        \end{equations*}\right.
      \]
      where the first two cells are taken along $B\to B^{(m')}$.
      When $d\geq2$, under $(B^{(m)})_{\leq d-2}\simeq B_{\leq d-2}$ we have $(\theta^*)_{\leq d-2}\simeq\id_{B_{\leq d-2}}$.
      For every map $u\colon E'\to E$, let $(B')^{(\bullet)}$ be the expansion of the same $B$ for $\pi'=\pi\circ u$.
      The induced square from $(B')^{(\bullet)}$ to $B^{(\bullet)}$ over $\Bdeloop{d-1}(\mathbb F(u)^{\bullet})$ is cartesian in $\Fun(\Delta^{\op},\Catn{d-1})$, and the degree-$0$ fibre of the grading is $\const(B)$.
      \item Evaluating at $c_{d-1}$ defines a graded simplicial space
      \[
        V_\bullet:=\Map\bigl(c_{d-1},B^{(\bullet)}\bigr)\longrightarrow G_{\mathbb F(E)}^{(1)}
        \qquad\textnormal{in }\Fun(\Delta^{\op},\Spa),
      \]
      natural in $(B,E,\pi)$, with $V_0\simeq\Map(c_{d-1},B)$, degree-$0$ fibre $\const(V_0)$, and cartesian base-change square over $G_{\mathbb F(u)}^{(1)}$ for every $u\colon E'\to E$.
      For every finite set $L$ and positive weighting $w_E\colon E\to\N^L\setminus\{0\}$ (inducing $\bar w\colon\mathbb F(E)\to\N^L$), the composite $V_\bullet\to G_{\mathbb F(E)}^{(1)}\xrightarrow{G_{\bar w}^{(1)}}G_{\N^L}^{(1)}$ satisfies \lk{equation.2.2}{Equation\nobreakspace 2.2\null } for every surjection $q\colon[m]\twoheadrightarrow[k]$ and every tuple $\vec\delta\in(\N^L)^k$, and in particular is degeneracy-invariant (\lk{definition.2.4.8}{Definition\nobreakspace 2.4.8\null }).
    \end{enumerate}
  \item\ilb{item:cpd-attachment-last-row-colimit}
    In the setting of~\lk{section*.179}{\textup{{\textup  {(b)}}\null }}, the Segalification $\Lseg V_\bullet$ is complete, with $(\Lseg V)_0\simeq V_0\simeq\Map(c_{d-1},B)$ and a natural equivalence over $V_0^2\times\mathbb F(E)$,
    \[
      (\Lseg V)_1\xrightarrow{\ \simeq\ }\Map\bigl(c_d,B[\pi]\bigr),
    \]
    whose two faces $(d_1,d_0)$ are the $(d-1)$-source and $(d-1)$-target maps to $\Map(c_{d-1},B)^2$.
    Moreover:
    \begin{enumerate}[label=\textup{(\arabic*)}]
      \item \emph{Coherent slot-generator maps.}
      Let $K$ be a small $\infty$-category, let $\beta\colon K\to\Delta^{\op}$ be a functor, and let $\sigma\colon\const_K(\langle1\rangle)\Rightarrow\Phi_1\circ\beta$ be a natural transformation in $\Fun(K,\Fin_*)$ with $\sigma_k(1)\neq+$ for every $k\in K$ (\lk{definition.2.3.5}{Definition\nobreakspace 2.3.5\null }).
      There is a canonical natural transformation
      \[
        \omega_\sigma\colon\const_K(E)\Longrightarrow\Map\bigl(c_{d-1},B^{(\beta(-))}\bigr)
        \qquad\textnormal{in }\Fun(K,\Spa)
      \]
      whose value at $k\in K$ with $\beta(k)=[m]$ is $e\mapsto\gamma_m(e,\sigma_k(1))$.
      Its composite with the grading $V_{\beta(-)}\to G_{\mathbb F(E)}^{(1)}(\beta(-))=\mathbb F(E)^{\beta(-)}$ is $\mathbb F(E)(\sigma)\circ\mathrm{gen}\colon\const_K(E)\to\const_K(\mathbb F(E))\to\mathbb F(E)^{\beta(-)}$, where $\mathrm{gen}$ is the generator map of \lk{construction.2.3.20}{Construction\nobreakspace 2.3.20\null }.
      At $K=\ast$, $\beta(\ast)=[1]$ and $\sigma_\ast(1)=1$, the composite of $\omega_1\colon E\to V_1$ with the Segalification unit $V_1\to(\Lseg V)_1\simeq\Map(c_d,B[\pi])$ is the attached-generator map $\gamma_\pi\colon E\to\Map(c_d,B[\pi])$ (\lk{definition.2.1.1}{Definition\nobreakspace 2.1.1\null }).
      \item \emph{Normalized necklace colimit.}
      For every finite set $L$, positive weighting $w_E\colon E\to\N^L\setminus\{0\}$, and non-zero degree $\vec d\in\N^L\setminus\{0\}$, the canonical cocone map induces a natural equivalence in $\Spa_{/(V_0^2\times\mathbb F(E)_{\vec d})}$,
      \[
        \colim_{(T,\alpha)\in\cJ_{\vec d}^{\op}}V(T,\alpha)
        \xrightarrow{\ \simeq\ }
        \Map\bigl(c_d,B[\pi]\bigr)_{\vec d},
      \]
      and on fibres over every $(u_-,u_+)\in\Map(c_{d-1},B)^2$.
      In particular, taking $L=\{\ast\}$, $w_E\equiv1$, and $\vec d=1$ yields a natural equivalence in $\Spa_{/(V_0^2\times E)}$,
      \[
        \Map\bigl(c_{d-1},B^{(1)}\bigr)_{\deg=1}
        =V_{1,\deg=1}
        \xrightarrow{\ \simeq\ }
        \Map\bigl(c_d,B[\pi]\bigr)_{\deg=1}.
      \]
    \end{enumerate}
  \item\ilb{item:cpd-attachment-last-row-retractive}
    Let $C\in\Catn{d}$ ($d\geq1$) and $x\in\Map(c_d,C)$.
    Form the $d$-cell attachment $C[x^+]:=C\amalg_{\partial c_d}c_d$ along $\partial x$, with the retraction $\pi_x\colon C[x^+]\to C$ sending $x^+\mapsto x$, and the $(d+1)$-cell attachment $(\iota C)[\epsilon_x]:=(\iota C)\amalg_{\partial c_{d+1}}c_{d+1}$ along $\partial(\walkingid^*x)=(x,x)$, with the retraction $\pi_{\epsilon_x}$ to $\iota C$ sending $\epsilon_x\mapsto\walkingid^*x$ (\lk{definition.2.1.1}{Definition\nobreakspace 2.1.1\null }, \lk{section*.54}{Proposition\nobreakspace 1.1.24\null \nobreakspace\textup{{\textup  {(i)}}\null }}).
    The expansion~\lk{section*.179}{\textup{{\textup  {(b)}}\null }} of $\iota C$ in dimension $d+1$ is the two-sided bar construction
    \[
      (\iota C)^{(\bullet)}\simeq B_\bullet(C,C[x^+],C)
      \qquad\textnormal{in }\Fun\bigl(\Delta^{\op},(\Catn{d})_{C//C}\bigr)
    \]
    of the retractive object $C[x^+]$ under $\amalg_C$, and the Segalification unit in degree~$1$ defines the identity linearization map
    \[
      \ell_{C,x}\colon N_d\bigl(C[x^+]\bigr)\longrightarrow\bigl(N_{d+1}((\iota C)[\epsilon_x])\bigr)_{\bullet,1}.
    \]
    It sends $N_dC$ to its identity section and $x^+$ to $\epsilon_x$, and both last-direction faces compose with it to $N_d(\pi_x)$.
    It is natural in $(C,x)\in(\Catn{d})_{c_d/}$ and in retractive substitutions: for $z\in\Map(c_d,C)$ and $\psi_m\colon C[x^+]\to C[z^+]$ in $(\Catn{d})_{C//C}$ sending $x^+\mapsto m$, it intertwines $\psi_m$ with the functor $\Psi_m\colon(\iota C)[\epsilon_x]\to(\iota C)[\epsilon_z]$ under and over $\iota C$ that sends $\epsilon_x\mapsto\ell_{C,z}(m)$ with the boundary identification given by $\psi_m$.
    For every $w\in\Map(c_d,C)$, it induces an equivalence on the degree-$1$ fibres of the retractions,
    \[
      \begin{aligned}
        &\fib_w\Bigl(\Map\bigl(c_d,C[x^+]\bigr)_{\deg_{x^+}=1}\to\Map(c_d,C)\Bigr)\\
        &\qquad\xrightarrow{\ \simeq\ }
        \fib_{\walkingid^*w}\Bigl(\Map\bigl(c_{d+1},(\iota C)[\epsilon_x]\bigr)_{\deg_{\epsilon_x}=1}\to\Map(c_{d+1},\iota C)\Bigr).
      \end{aligned}
    \]
\end{enumerate}
\end{theorem}
\begin{proof}[prf:cpd-attachment-last-row]
\emph{Assertion~\lk{section*.178}{\textup{{\textup  {(a)}}\null }}.}
Write $R=N_dB\in\Fun((\Delta^{\op})^d,\Spa)$ and $W(E)=N_d^{\mathrm{pw}}(B,\pi)=R\amalg_{E\times N_d\partial c_d}(E\times N_dc_d)$ (\lk{notation.2.3.3}{Notation\nobreakspace 2.3.3\null }).
By \lk{lemma.2.3.21}{Lemma\nobreakspace 2.3.21\null }, \lk{lemma.2.3.9}{Lemma\nobreakspace 2.3.9\null }, \lk{theorem.2.3.22}{Theorem\nobreakspace 2.3.22\null }, and \lk{definition.2.3.10}{Definition\nobreakspace 2.3.10\null }, the $G_{\mathbb F(E)}$-grading $N_d(B[\pi])\simeq\Lseg_d\cdots\Lseg_1W(E)\to G_{\mathbb F(E)}$ is $N_d(g_\pi)$ for a canonical grading functor $g_\pi\colon B[\pi]\to\Bdeloop{d}\mathbb F(E)$ in $\Catn{d}$, natural in $(B,E,\pi)$.
Given $u\colon E'\to E$ with $\pi'=\pi\circ u$, compare $W(E')\to W(E)$ over $G_{\mathbb F(u)}\colon G_{\mathbb F(E')}\to G_{\mathbb F(E)}$.
At every grid $\mathbf m\in(\Delta^{\op})^d$, put $I=\Phi_d^\circ(\mathbf m)$.
By \lk{section*.149}{Lemma\nobreakspace 2.3.17\null \nobreakspace\textup{{\textup  {(i)}}\null }} and \lk{construction.2.3.20}{Construction\nobreakspace 2.3.20\null },
\[
  W(E)_{\mathbf m}\simeq R_{\mathbf m}\amalg\coprod_{\mathbf s\in I}E
  \qquad\textnormal{in }\Spa_{/\mathbb F(E)^I},
\]
where $R_{\mathbf m}$ lies over $0$ and the $\mathbf s$-th summand maps by $\mathrm{gen}$ to the coordinate $\mathbf s$ and by $0$ to the others.
Pullback along $\mathbb F(u)^I\colon\mathbb F(E')^I\to\mathbb F(E)^I$ preserves this coproduct \cite[{Corollary~7.7.3.23, \href{https://kerodon.net/tag/05V5}{Tag\nobreakspace 05V5}}]{Lur18}.
The homomorphism $\mathbb F(u)$ preserves degrees and is $\id_\ast$ in degree~$0$ and $u$ in degree~$1$ (\lk{notation.2.3.4}{Notation\nobreakspace 2.3.4\null }), so
\[
  \ast\mathop{\times}_{\mathbb F(E)}\mathbb F(E')\simeq\ast,
  \qquad
  E\mathop{\times}_{\mathbb F(E)}\mathbb F(E')\simeq E'.
\]
Hence the pullback of $W(E)_{\mathbf m}$ is $R_{\mathbf m}\amalg\coprod_{\mathbf s\in I}E'\simeq W(E')_{\mathbf m}$, and the square $W(E')\to W(E)$ over $G_{\mathbb F(u)}$ is cartesian in $\Fun((\Delta^{\op})^d,\Spa)$.

Every coordinate row of $G_{\mathbb F(u)}$ is the bar construction of a finite power of $\mathbb F(u)$ (\lk{construction.2.3.6}{Construction\nobreakspace 2.3.6\null }).
By \lk{proposition.A.5.8}{Proposition\nobreakspace A.5.8\null }, $\mathbb F(u)$ is equifibered, so every finite power of $\mathbb F(u)$ is equifibered and hence every coordinate row of $G_{\mathbb F(u)}$ is cartesian on $d^1\colon[1]\to[2]$, therefore cartesian on necklaces (\lk{lemma.2.2.7}{Lemma\nobreakspace 2.2.7\null }).
Since $G_{\mathbb F(E')}$ and $G_{\mathbb F(E)}$ are Segal in all $d$ directions (\lk{lemma.2.3.8}{Lemma\nobreakspace 2.3.8\null }, \lk{lemma.2.3.9}{Lemma\nobreakspace 2.3.9\null }), successive applications of \lk{section*.132}{Lemma\nobreakspace 2.2.9\null \nobreakspace\textup{{\textup  {(ii)}}\null }} across $\Lseg_1,\ldots,\Lseg_d$ preserve this cartesian square and end in a cartesian square of nerves $N_d(B[\pi'])\to N_d(B[\pi])$ over $G_{\mathbb F(u)}$ (\lk{theorem.2.3.22}{Theorem\nobreakspace 2.3.22\null }).
Because $N_d\colon\Catn{d}\hookrightarrow\Fun((\Delta^{\op})^d,\Spa)$ is fully faithful and preserves limits (\lk{theorem.A.3.6}{Theorem\nobreakspace A.3.6\null }), the square of~\lk{section*.178}{\textup{{\textup  {(a)}}\null }} is cartesian in $\Catn{d}$.
Taking $E'=\varnothing$ gives $B[\pi']\simeq B$ and $\mathbb F(\varnothing)\simeq\ast$, identifying the degree-$0$ fibre with $B$.
For a point $u=e\colon\ast\to E$, applying $\Map(c_d,-)$ in degree~$1$, where $\Map(c_d,\Bdeloop{d}\mathbb F(E))_{\deg=1}\simeq E$, identifies the fibre of $\Map(c_d,B[\pi])_{\deg=1}\to E$ over $e$ with $\Map(c_d,B[\pi(e)])_{\deg=1}$, naturally in $e$.
The total space of this family is the integral.
A retraction $B[\pi]\to B$ of $B\to B[\pi]$ restricts along each $B[\pi(e)]\to B[\pi]$ to a retraction, so the equivalence is then over $\Map(c_d,B)$.

\emph{Assertion~\lk{section*.179}{\textup{{\textup  {(b)}}\null }}.}
Let $P=\Lseg_{d-1}\cdots\Lseg_1N_d^{\mathrm{pw}}(B,\pi)$ (with $P=N_1^{\mathrm{pw}}(B,\pi)$ for $d=1$) and $V_\bullet=P_{1^{d-1},\bullet}$.
For $d=1$, $P_m=B\amalg(E\times\{1,\ldots,m\})=B^{(m)}$ in $\Catn{0}=\Spa$ with simplicial action given by \lk{section*.46}{Lemma\nobreakspace 1.1.19\null \nobreakspace\textup{{\textup  {(i)}}\null }} (\lk{equation.1.2}{Equation\nobreakspace 1.2\null }) and grading $P_m\to\mathbb F(E)^m=\Bdeloop{0}(\mathbb F(E)^m)$ (\lk{lemma.2.3.21}{Lemma\nobreakspace 2.3.21\null }); base change over $\mathbb F(u)^m$ is the cartesian square from~\lk{section*.178}{\textup{{\textup  {(a)}}\null }} at $d=1$ before $\Lseg_1$.
For $d\geq2$, \lk{lemma.2.4.12}{Lemma\nobreakspace 2.4.12\null } gives natural equivalences $P_{-,m}\simeq N_{d-1}(B^{(m)})$ and $V_m\simeq\Map(c_{d-1},B^{(m)})$ in $[m]\in\Delta^{\op}$ with simplicial action given by \lk{lemma.2.3.18}{Lemma\nobreakspace 2.3.18\null }.
Because $N_{d-1}\colon\Catn{d-1}\hookrightarrow\Fun((\Delta^{\op})^{d-1},\Spa)$ is fully faithful (\lk{theorem.A.3.6}{Theorem\nobreakspace A.3.6\null }), $m\mapsto P_{-,m}$ defines the simplicial object $B^{(\bullet)}\in\Fun(\Delta^{\op},\Catn{d-1})$, natural in $(B,E,\pi)$, and the $G_{\mathbb F(E)}$-grading of \lk{lemma.2.3.21}{Lemma\nobreakspace 2.3.21\null } restricts at $m_d=m$ to $(G_{\mathbb F(E)})_{-,m}\simeq G_{\mathbb F(E)^m}^{(d-1)}\simeq N_{d-1}(\Bdeloop{d-1}(\mathbb F(E)^m))$ (\lk{construction.2.3.6}{Construction\nobreakspace 2.3.6\null }, \lk{definition.2.3.10}{Definition\nobreakspace 2.3.10\null }), defining the natural grading $B^{(\bullet)}\to\Bdeloop{d-1}(\mathbb F(E)^{\bullet})$.
By \lk{lemma.2.3.18}{Lemma\nobreakspace 2.3.18\null }, each $\theta^*\colon B^{(m)}\to B^{(m')}$ fixes $B$ and acts on the attached generators by the stated three-branch rule; for $d\geq2$, $(B^{(m)})_{\leq d-2}\simeq B_{\leq d-2}$ (\lk{corollary.2.3.24}{Corollary\nobreakspace 2.3.24\null }) and $\theta^*$ fixes $B$, so $(\theta^*)_{\leq d-2}\simeq\id_{B_{\leq d-2}}$.
Applying $\Lseg_1,\ldots,\Lseg_{d-1}$ to the pointwise cartesian square of~\lk{section*.178}{\textup{{\textup  {(a)}}\null }} (just as in~\lk{section*.178}{\textup{{\textup  {(a)}}\null }}, via \lk{proposition.A.5.8}{Proposition\nobreakspace A.5.8\null }, \lk{lemma.2.2.7}{Lemma\nobreakspace 2.2.7\null }, and \lk{section*.132}{Lemma\nobreakspace 2.2.9\null \nobreakspace\textup{{\textup  {(ii)}}\null }}) proves that $(B')^{(\bullet)}\to B^{(\bullet)}$ is cartesian over $\Bdeloop{d-1}(\mathbb F(u)^{\bullet})$ with degree-$0$ fibre $\const(B)$.
Evaluating at $c_{d-1}$ (which is evaluating $P_{-,\bullet}$ at $1^{d-1}$) gives $V_\bullet=\Map(c_{d-1},B^{(\bullet)})\to G_{\mathbb F(E)}^{(1)}$ with $V_0\simeq\Map(c_{d-1},B)$, cartesian base change over $G_{\mathbb F(u)}^{(1)}$, and degree-$0$ fibre $\const(V_0)$.
It remains to prove degeneracy invariance \lk{equation.2.2}{Equation\nobreakspace 2.2\null } for every surjection and every tuple in $(\N^L)^k$.
Let $W=W(E)$ as in~\lk{section*.178}{\textup{{\textup  {(a)}}\null }}, let $m\geq k\geq0$, and let $q\colon[m]\twoheadrightarrow[k]$ be a surjection in $\Delta$.
Let $I_q=\{r_1<\cdots<r_k\}\subseteq\{1,\ldots,m\}$ be the set of indices $r\in\{1,\ldots,m\}$ satisfying $q(r-1)<q(r)$, with $I_q=\varnothing$ when $k=0$.
Define the zero-insertion map $z_q\colon(G_{\mathbb F(E)}^{(d-1)})^k\to(G_{\mathbb F(E)}^{(d-1)})^m$ placing the $t$-th input coordinate in slot $r_t\in I_q$ ($1\leq t\leq k$) and $0$ in every slot $r\notin I_q$.
Because $B\in\Catn{d-1}$, for every $\mathbf m'\in(\Delta^{\op})^{d-1}$ we have $(N_dB)_{\mathbf m',k}\simeq(N_{d-1}B)_{\mathbf m'}\simeq(N_dB)_{\mathbf m',m}$ (\lk{section*.54}{Proposition\nobreakspace 1.1.24\null \nobreakspace\textup{{\textup  {(i)}}\null }}).
By \lk{section*.149}{Lemma\nobreakspace 2.3.17\null \nobreakspace\textup{{\textup  {(i)}}\null }}, \lk{section*.46}{Lemma\nobreakspace 1.1.19\null \nobreakspace\textup{{\textup  {(i)}}\null }} (\lk{equation.1.2}{Equation\nobreakspace 1.2\null }), and \lk{section*.146}{Proposition\nobreakspace 2.3.16\null \nobreakspace\textup{{\textup  {(i)}}\null }}, for every $\mathbf m'\in(\Delta^{\op})^{d-1}$, the operator $q^*\colon W_{\mathbf m',k}\to W_{\mathbf m',m}$ acts as the identity on $(N_{d-1}B)_{\mathbf m'}$ and, for every $\mathbf s'\in\Phi_{d-1}^\circ(\mathbf m')$ and every $1\leq t\leq k$, carries the $(\mathbf s',t)$-th summand $E$ identically onto the $(\mathbf s',r_t)$-th summand $E$.
Since $\mathbb F(E)_0\simeq\ast$ is a summand of $\mathbb F(E)$ (\lk{notation.2.3.4}{Notation\nobreakspace 2.3.4\null }), $z_q$ is degreewise the inclusion of the components whose slots $r\notin I_q$ have degree~$0$.
For every $\mathbf s'\in\Phi_{d-1}^\circ(\mathbf m')$ and every $r\in\{1,\ldots,m\}\setminus I_q$, the $(\mathbf s',r)$-th summand $E$ has degree~$1$ in slot~$r$, so its pullback along $z_q$ is empty.
Hence the square
\[
  \dg{41}{142.09442pt}{32.40652pt}{29.1888pt}
\]
is cartesian in $\Fun((\Delta^{\op})^{d-1},\Spa)$ (and in $\Spa$ for $d=1$).

When $d=1$, we have $P=W$, so this square already exhibits $V_k\xrightarrow{q^*}V_m$ as cartesian over $z_q\colon\mathbb F(E)^k\to\mathbb F(E)^m$.
When $d\geq2$, the map $z_q$ is a finite product of identity maps on $G_{\mathbb F(E)}^{(d-1)}$ and zero-inclusion maps $0\colon\ast\to G_{\mathbb F(E)}^{(d-1)}$, so \lk{lemma.2.3.8}{Lemma\nobreakspace 2.3.8\null } and \lk{lemma.2.3.9}{Lemma\nobreakspace 2.3.9\null } show that $z_q$ is cartesian on necklaces in all $d-1$ directions and that both $(G_{\mathbb F(E)}^{(d-1)})^k$ and $(G_{\mathbb F(E)}^{(d-1)})^m$ are Segal in all $d-1$ directions.
Applying \lk{section*.132}{Lemma\nobreakspace 2.2.9\null \nobreakspace\textup{{\textup  {(ii)}}\null }} across $\Lseg_1,\ldots,\Lseg_{d-1}$ preserves this pullback on $P_{-,k}\to P_{-,m}$, and evaluating at $1^{d-1}$ gives a cartesian square $V_k\xrightarrow{q^*}V_m$ over $z_q\colon\mathbb F(E)^k\to\mathbb F(E)^m$.
For a positive weighting $w_E\colon E\to\N^L\setminus\{0\}$, every positive-degree summand of $\mathbb F(E)$ maps into $\N^L\setminus\{0\}$, so $\bar w^{-1}(0)=\mathbb F(E)_0\simeq\ast$.
Hence the square from $z_q\colon\mathbb F(E)^k\to\mathbb F(E)^m$ to the corresponding zero-insertion map $z_q^{\N^L}\colon(\N^L)^k\to(\N^L)^m$ is also cartesian.
Pasting both cartesian squares \cite[{Proposition~7.6.2.40, \href{https://kerodon.net/tag/03FZ}{Tag\nobreakspace 03FZ}}]{Lur18} and passing to fibres over $\vec\delta\in(\N^L)^k$ yields the equivalence $q^*\colon V_{\vec\delta}\xrightarrow{\simeq}V_{q^*\vec\delta}$.

\emph{Assertion~\lk{section*.180}{\textup{{\textup  {(c)}}\null }}.}
By \lk{theorem.2.3.22}{Theorem\nobreakspace 2.3.22\null }, $\Lseg_d P\simeq N_d(B[\pi])$ is a reduced complete $d$-fold Segal space.
Evaluating at $1^{d-1}$ in the first $d-1$ coordinates commutes with $\Lseg_d$, so $\Lseg V_\bullet\simeq(N_d(B[\pi]))_{1^{d-1},\bullet}$ is complete, with $(\Lseg V)_0\simeq(N_d B)_{1^{d-1},0}\simeq\Map(c_{d-1},B)$ and $(\Lseg V)_1\simeq(N_d(B[\pi]))_{1^d}\simeq\Map(c_d,B[\pi])$ over $V_0^2\times\mathbb F(E)$ (\lk{lemma.2.3.21}{Lemma\nobreakspace 2.3.21\null }), with outer faces $(d_1,d_0)$ equal to the $(d-1)$-source and $(d-1)$-target maps.

For~(1), by \lk{section*.149}{Lemma\nobreakspace 2.3.17\null \nobreakspace\textup{{\textup  {(i)}}\null }}, the canonical leg $E\times N_dc_d\to N_d^{\mathrm{pw}}(B,\pi)\to P$ evaluated at $(1^{d-1},\bullet)$ defines a natural transformation $\Omega\colon E\times(N_dc_d)_{1^{d-1},\bullet}\to V_\bullet$ in $\Fun(\Delta^{\op},\Spa)$.
For each $m\geq0$, $(N_dc_d)_{1^{d-1},m}=(N_d\partial c_d)_{1^{d-1},m}\amalg\Phi_1^\circ(m)$ is discrete, and the simplicial action on $\Phi_1^\circ(m)$ agrees with $\Phi_1$ wherever $\Phi_1$ does not hit~$+$ (\lk{section*.149}{Lemma\nobreakspace 2.3.17\null \nobreakspace\textup{{\textup  {(i)}}\null }}).
The elements $\sigma_k(1)\in\Phi_1^\circ(\beta(k))$ therefore define a natural transformation $\tilde\sigma\colon\const_K(\ast)\Rightarrow(N_dc_d)_{1^{d-1},\beta(-)}$ in $\Fun(K,\Spa)$.
Put $\omega_\sigma:=\Omega_{\beta(-)}\circ(\id_E\times\tilde\sigma)\colon\const_K(E)\Rightarrow V_{\beta(-)}$.
At $\beta(k)=[m]$ it is $e\mapsto\gamma_m(e,\sigma_k(1))$, by \lk{lemma.2.4.12}{Lemma\nobreakspace 2.4.12\null } for $d\geq2$ and by the formula for $P_m$ above for $d=1$.
By \lk{construction.2.3.20}{Construction\nobreakspace 2.3.20\null }, the composite of $\Omega$ with the grading $V_\bullet\to G_{\mathbb F(E)}^{(1)}$ is $\mathrm{gen}$ in the $i$-th coordinate and $0$ in the others on $E\times\{i\}$, $i\in\Phi_1^\circ(m)$, so the composite of $\omega_\sigma$ with $V_{\beta(-)}\to\mathbb F(E)^{\beta(-)}$ is $\mathbb F(E)(\sigma)\circ\mathrm{gen}$.
At $\beta(\ast)=[1]$ and $\sigma_\ast(1)=1$, the unique element of $\Phi_d^\circ(1^d)$ is $\id_{c_d}\in(N_dc_d)_{1^d}$.
Hence the composite of $\omega_1\colon E\to V_1$ with the $\Lseg_d$-unit $V_1\to(\Lseg V)_1\simeq\Map(c_d,B[\pi])$ sends $e$ to the image of $(e,\id_{c_d})$ under $E\times N_dc_d\to N_d(B[\pi])$, which is $\gamma_\pi(e)$ by adjunction (\lk{definition.2.1.1}{Definition\nobreakspace 2.1.1\null }).

For~(2), combine~\lk{section*.179}{\textup{{\textup  {(b)}}\null }}(2) with \lk{section*.174}{Lemma\nobreakspace 2.4.10\null \nobreakspace\textup{{\textup  {(b)}}\null }} applied to $V_\bullet\to G_{\mathbb F(E)}^{(1)}\to G_{\N^L}^{(1)}$; taking $L=\{\ast\}$, $w_E\equiv1$, and $\vec d=1$ applies \lk{section*.175}{Lemma\nobreakspace 2.4.10\null \nobreakspace\textup{{\textup  {(c)}}\null }}.

\emph{Assertion~\lk{section*.181}{\textup{{\textup  {(d)}}\null }}.}
Apply~\lk{section*.179}{\textup{{\textup  {(b)}}\null }}--\lk{section*.180}{\textup{{\textup  {(c)}}\null }} in dimension $d+1\geq2$ to $B=\iota C\in\Catn{d}$, $E=\ast$, and $\pi=\partial(\walkingid^*x)=(x,x)\in\Map(\partial c_{d+1},\iota C)$, which factors through the fold $\nabla\colon\partial c_{d+1}\to c_d$ followed by $x\colon c_d\to C$.
The functors $N_d\nabla$ and $\walkingid\colon c_{d+1}\to c_d$ retract $N_d\partial c_{d+1}$ and $(N_{d+1}c_{d+1})_{-,\bullet}$ onto $N_dc_d$, with $N_d\sigma_d^-$ and its image as compatible sections.
In the strict $1$-category $\Fun(\Delta^{\op},\Fun((\Delta^{\op})^d,\Set)_{N_dc_d//N_dc_d})$, form the pointwise pushout
\[
  Q_\bullet:=\const(N_dc_d)\mathop{\amalg}_{\const(N_d\partial c_{d+1})}(N_{d+1}c_{d+1})_{-,\bullet}.
\]
By \lk{lemma.2.3.18}{Lemma\nobreakspace 2.3.18\null } (in dimension $d+1\geq2$), $Q_\bullet$ is strictly isomorphic as a $1$-categorical simplicial object to the coproduct two-sided bar construction $B_\bullet(N_dc_d,Q_1,N_dc_d)=(Q_1\otimes_{N_dc_d}-)\circ\Phi_1$ of $Q_1=N_dc_d\amalg_{N_d\partial c_d}N_dc_d$ with fold retraction $\nabla\colon Q_1\to N_dc_d$: on degree $m$, the $m$ complementary copies of $N_dc_d$ form $Q_1^{\amalg_{N_dc_d} m}$, inner faces fold adjacent copies, outer faces collapse end copies along $\nabla$, and degeneracies insert $N_dc_d$.
The boundary inclusion into $(N_{d+1}c_{d+1})_{-,m}$ is levelwise injective (\lk{section*.58}{Lemma\nobreakspace 1.1.27\null \nobreakspace\textup{{\textup  {(ii)}}\null }}), as is its constant extension.
Its pushout induces the levelwise monomorphism $N_dc_d\to Q_1$ used in the iterated bar coproducts.
Thus \lk{lemma.1.1.6}{Lemma\nobreakspace 1.1.6\null } upgrades this strict isomorphism to a coherent equivalence $Q_\bullet\simeq B_\bullet(N_dc_d,Q_1,N_dc_d)$ in $\Fun(\Delta^{\op},\Fun((\Delta^{\op})^d,\Spa)_{N_dc_d//N_dc_d})$.
Let $F_d$ be the left adjoint of $N_d$ (\lk{theorem.A.3.6}{Theorem\nobreakspace A.3.6\null }).
The functor $T\mapsto F_d(N_dC\amalg_{N_dc_d}T)$ from retractive objects over $N_dc_d$ to $(\Catn{d})_{C//C}$, formed with $N_dx\colon N_dc_d\to N_dC$, preserves finite coproducts and sends $N_dc_d$ to $C$.
For $T=Q_m$, the pushout $N_dC\amalg_{N_dc_d}Q_m$ is the slice at $m_{d+1}=m$ of the pointwise attachment of $\epsilon_x$ to $\iota C$, whose partial Segalification is $N_d((\iota C)^{(m)})$ (\lk{lemma.2.4.12}{Lemma\nobreakspace 2.4.12\null }).
Since $F_d$ inverts partial Segalification, the functor sends $Q_\bullet$ to $(\iota C)^{(\bullet)}$, and in particular $Q_1$ to $C[x^+]$.
Hence $(\iota C)^{(\bullet)}\simeq B_\bullet(C,C[x^+],C)$ in $\Fun(\Delta^{\op},(\Catn{d})_{C//C})$, naturally in $(C,x)\in(\Catn{d})_{c_d/}$.

Let $\psi_m\colon C[x^+]\to C[z^+]$ in $(\Catn{d})_{C//C}$ send $x^+\mapsto m$, with its homotopy $h\colon\pi_z(m)\simeq x$ over $C$.
The simplicial map $B_\bullet(C,\psi_m,C)\colon B_\bullet(C,C[x^+],C)\to B_\bullet(C,C[z^+],C)$ induces, after $N_d$ and $\Lseg_{d+1}$, a functor $(\iota C)[\epsilon_x]\to(\iota C)[\epsilon_z]$ under and over $\iota C$ that sends $\epsilon_x\mapsto\ell_{C,z}(m)$ (by~\lk{section*.180}{\textup{{\textup  {(c)}}\null }}(1)).
By naturality of the $\Lseg_{d+1}$-unit for the augmentation of $B_\bullet(C,C[z^+],C)$ to $C$, the retraction $\pi_{\epsilon_z}$ sends $\ell_{C,z}(m)$ to $\walkingid^*\pi_z(m)$.
Since $((\iota C)[\epsilon_z])_{\leq d}\simeq\iota C$ (\lk{corollary.2.3.24}{Corollary\nobreakspace 2.3.24\null }), the homotopy $\walkingid^*h\colon\walkingid^*\pi_z(m)\simeq\walkingid^*x$ restricts to an identification of $\partial\ell_{C,z}(m)$ with the image of $\partial(\walkingid^*x)$.
The cell $\ell_{C,z}(m)$ and this identification define $\Psi_m$ (\lk{definition.2.1.1}{Definition\nobreakspace 2.1.1\null }), and they are the values of the functor induced by $\psi_m$.
Naturality of the $\Lseg_{d+1}$-unit at degree~$1$ gives both naturality properties of $\ell_{C,x}$.

There is one slot at $m=1$, so the grading of $(\iota C)^{(1)}$ is that of $C[x^+]$ (\lk{construction.2.3.20}{Construction\nobreakspace 2.3.20\null }, \lk{lemma.2.3.21}{Lemma\nobreakspace 2.3.21\null }).
Hence~\lk{section*.180}{\textup{{\textup  {(c)}}\null }}(2) at $L=\{\ast\}$, $w_E\equiv1$, $\vec d=1$ shows that $\ell_{C,x}$ induces an equivalence
\[
  \Map\bigl(c_d,C[x^+]\bigr)_{\deg_{x^+}=1}\xrightarrow{\ \simeq\ }\Map\bigl(c_{d+1},(\iota C)[\epsilon_x]\bigr)_{\deg_{\epsilon_x}=1}.
\]
The maps $(\sigma_d^\pm)^*$ are inverse to $\walkingid^*\colon\Map(c_d,C)\xrightarrow{\simeq}\Map(c_{d+1},\iota C)$ (\lk{lemma.1.1.32}{Lemma\nobreakspace 1.1.32\null }) and identify $(\pi_{\epsilon_x})_*$ with the last-direction faces $d_1,d_0$ (\lk{corollary.2.3.24}{Corollary\nobreakspace 2.3.24\null }).
Thus the equivalence intertwines $(\pi_x)_*$ with $(\pi_{\epsilon_x})_*$ over $\walkingid^*$, and passing to fibres over $w$ and $\walkingid^*w$ proves the claim.
\end{proof}

\begin{lemma}[Weights extend uniquely to functors to $\Bdeloop{n}\N$]
\label{lem:past-synthesis-degree-additive}
Assume \lk{hypothesis.2.3.2}{Hypothesis\nobreakspace 2.3.2\null } with $B\in\Catn{n-1}$.
For every map $w\colon E\to\N$ of spaces, the space of functors $F\colon B[\pi]\to\Bdeloop{n}\N$ (\lk{definition.2.3.11}{Definition\nobreakspace 2.3.11\null }) such that $F_*\circ\gamma_\pi\simeq w$ in $\Map_{\Spa}(E,\N)$ (\lk{section*.140}{Lemma\nobreakspace 2.3.12\null \nobreakspace\textup{{\textup  {(ii)}}\null }}) is contractible.
\end{lemma}
\begin{proof}[prf:past-synthesis-degree-additive]
By \lk{section*.139}{Lemma\nobreakspace 2.3.12\null \nobreakspace\textup{{\textup  {(i)}}\null }} and \lk{section*.72}{Lemma\nobreakspace 1.1.29\null \nobreakspace\textup{{\textup  {(iii)}}\null }}, $\Map(T,\Bdeloop{n}\N)\simeq\Map(T,\{\bullet\})\simeq\ast$ for every $T\in\Catn{n-1}$.
Because $B,\partial c_n\in\Catn{n-1}$, mapping the defining pushout of $B[\pi]$ (\lk{definition.2.1.1}{Definition\nobreakspace 2.1.1\null }) into $\Bdeloop{n}\N$ yields an equivalence $\Map(B[\pi],\Bdeloop{n}\N)\xrightarrow{\simeq}\Map_{\Spa}(E,\Map(c_n,\Bdeloop{n}\N))\simeq\Map_{\Spa}(E,\N)$ given by $F\mapsto F_*\circ\gamma_\pi$ (\lk{lemma.1.1.9}{Lemma\nobreakspace 1.1.9\null }, \lk{section*.140}{Lemma\nobreakspace 2.3.12\null \nobreakspace\textup{{\textup  {(ii)}}\null }}).
Hence the fibre over $w$ is contractible.
\end{proof}

\begin{definition}[Weighted and unweighted degrees of an attachment]
\label{def:cpd-weighted-degree}
Under \lk{hypothesis.2.3.2}{Hypothesis\nobreakspace 2.3.2\null } with $B\in\Catn{n-1}$, for every map $w\colon E\to\N$, write $\deg_w\colon\Map(c_n,B[\pi])\to\N$ for the map on $n$-cells induced by the functor $B[\pi]\to\Bdeloop{n}\N$ of \lk{lemma.2.4.14}{Lemma\nobreakspace 2.4.14\null }.
For the constant weight $w=1$, write $\deg_n=\deg_1$.
\end{definition}

\begin{lemma}[Degrees are additive and agree with the $G_{\N}$-grading]
\label{lem:cpd-degree-properties}
Assume \lk{hypothesis.2.3.2}{Hypothesis\nobreakspace 2.3.2\null } with $B\in\Catn{n-1}$, and let $w\colon E\to\N$ be a map of spaces, with degree map $\deg_w$ (\lk{definition.2.4.15}{Definition\nobreakspace 2.4.15\null }).
\begin{enumerate}[label=\textup{(\roman*)}]
  \item\ilb{item:cpd-degree-properties-additive}
    For every $e\in E$, every $(n-1)$-cell $y$ of $B[\pi]$, every $0\leq i<n$, and every composable pair $(u,v)$ of $n$-cells of $B[\pi]$ in direction $i$,
    \[
      \deg_w\bigl(\gamma_\pi(e)\bigr)=w(e),
      \qquad
      \deg_w(\walkingid^*y)=0,
      \qquad
      \deg_w(v\circ_iu)=\deg_w(v)+\deg_w(u).
    \]
  \item\ilb{item:cpd-degree-properties-grading}
    For $w=1$, the functor $B[\pi]\to\Bdeloop{n}\N$ of \lk{lemma.2.4.14}{Lemma\nobreakspace 2.4.14\null } agrees under $N_n$ with the $G_{\N}$-grading $N_n(B[\pi])\to G_{\N}$ of \lk{lemma.2.3.21}{Lemma\nobreakspace 2.3.21\null } and \lk{theorem.2.3.22}{Theorem\nobreakspace 2.3.22\null }.
  \item\ilb{item:cpd-degree-properties-functorial}
    For every second top-cell attachment $B'[\pi']$ with $B'\in\Catn{n-1}$, every functor $f\colon B[\pi]\to B'[\pi']$, and every weight $w'\colon E'\to\N$, setting $w=\deg_{w'}\circ f_*\circ\gamma_\pi$ gives $\deg_{w'}(f_*(x))=\deg_w(x)$ for every $x\in\Map(c_n,B[\pi])$.
\end{enumerate}
\end{lemma}
\begin{proof}[prf:cpd-degree-properties]
Assertion~\lk{section*.184}{\textup{{\textup  {(i)}}\null }} follows from \lk{lemma.2.4.14}{Lemma\nobreakspace 2.4.14\null } and \lk{lemma.2.3.12}{Lemma\nobreakspace 2.3.12\null }.
For~\lk{section*.185}{\textup{{\textup  {(ii)}}\null }}, $N_n(\Bdeloop{n}\N)\simeq G_{\N}$ (\lk{definition.2.3.11}{Definition\nobreakspace 2.3.11\null }), and the $G_{\N}$-grading of \lk{lemma.2.3.21}{Lemma\nobreakspace 2.3.21\null } takes value $1$ on generators (\lk{construction.2.3.20}{Construction\nobreakspace 2.3.20\null }), so uniqueness in \lk{lemma.2.4.14}{Lemma\nobreakspace 2.4.14\null } identifies it with the functor for $w=1$.
For~\lk{section*.186}{\textup{{\textup  {(iii)}}\null }}, the composite $B[\pi]\xrightarrow{f}B'[\pi']\to\Bdeloop{n}\N$ has value $w$ on generators, so uniqueness in \lk{lemma.2.4.14}{Lemma\nobreakspace 2.4.14\null } gives $\deg_{w'}\circ f_*=\deg_w$.
\end{proof}

\begin{notation}[Unweighted degrees of a computad]
\label{not:mol-degree}
For $X\in\Cpd_n$ and $1\leq j\leq n$, define $\deg_j\colon\Map(c_j,\Free X)\to\N$ as the composite of the truncation equivalence $\Map(c_j,\Free X)\simeq\Map(c_j,\Free X_{\leq j})$ (\lk{corollary.2.4.1}{Corollary\nobreakspace 2.4.1\null }) with the unweighted degree $\deg_j\colon\Map(c_j,\Free X_{\leq j})\to\N$ of \lk{definition.2.4.15}{Definition\nobreakspace 2.4.15\null } applied to $\Free X_{\leq j}=(\Free X_{<j})[\partial_j]$.
\end{notation}

\begin{notation}[Degree-one cells and boundary excesses]
\label{not:cpd-degree-excess}
Assume \lk{hypothesis.2.3.2}{Hypothesis\nobreakspace 2.3.2\null } with $B=\Free X$ for some $X\in\Cpd_{n-1}$.
Write $\Map(c_n,B[\pi])_{\deg=1}=\Map(c_n,B[\pi])\times_{\N}\{1\}$, with label map $\ell_n\colon\Map(c_n,B[\pi])_{\deg=1}\to E$, for the degree-one fibre of the $G_{\mathbb F(E)}$-grading of \lk{lemma.2.3.21}{Lemma\nobreakspace 2.3.21\null } and \lk{theorem.2.3.22}{Theorem\nobreakspace 2.3.22\null }.
Using the unweighted degrees $\deg_j$ of \lk{notation.2.4.17}{Notation\nobreakspace 2.4.17\null } under $\Map(c_j,B[\pi])\simeq\Map(c_j,\Free X)$ (\lk{corollary.2.3.24}{Corollary\nobreakspace 2.3.24\null }, \lk{section*.72}{Lemma\nobreakspace 1.1.29\null \nobreakspace\textup{{\textup  {(iii)}}\null }}), define the \emph{boundary excesses} on $\Map(c_n,B[\pi])_{\deg=1}$ by
\[
  \delta_j^\epsilon(x)=\deg_j(x\sigma_j^\epsilon)-\deg_j\bigl(\gamma_\pi(\ell_n(x))\sigma_j^\epsilon\bigr)
  \qquad(1\leq j<n,\ \epsilon\in\{-,+\}).
\]
\end{notation}

\begin{construction}[Auxiliary attachments over truncations of a free base]
\label{con:cpd-auxiliary-attachments}
In the setting of \lk{notation.2.4.18}{Notation\nobreakspace 2.4.18\null }, put $B_j=\Free(X_{\leq j})\simeq B_{\leq j}$ for $0\leq j<n$ (\lk{corollary.2.4.1}{Corollary\nobreakspace 2.4.1\null }).
For $0\leq j<n$, define $e_j^\pm\colon E\to\Map(c_j,B_j)$ as the composite of $\pi\colon E\to\Map(\partial c_n,B)$ with restriction along the $j$-face inclusion $\sigma_j^\pm\colon c_j\to\partial c_n$ and the equivalence $\Map(c_j,B)\simeq\Map(c_j,B_j)$ (\lk{section*.72}{Lemma\nobreakspace 1.1.29\null \nobreakspace\textup{{\textup  {(iii)}}\null }}).
For $1\leq j<n$, define $\beta_j\colon E\to\Map(\partial c_j,B_{j-1})$ as the composite of $\pi$ with restriction along $\partial c_j\hookrightarrow\partial c_n$ and the equivalence $\Map(\partial c_j,B)\simeq\Map(\partial c_j,B_{j-1})$; set $\beta_n=\pi$.
For $1\leq j\leq n$, set $A_j=B_{j-1}[\beta_j]\in\Catn{j}$ (so $A_n=B[\pi]$), and write $D_j=\Map(c_j,A_j)_{\deg=1}$ with label map $\ell_j\colon D_j\to E$ for the degree-one fibre of the $G_{\mathbb F(E)}$-grading of $A_j$.
For $1\leq j<n$, form the attachment $B_j[\beta_j]\in\Catn{j}$ along $B_{j-1}\to B_j$, write $Q_j=\Map(c_j,B_j[\beta_j])_{\deg=1}$ for the degree-one fibre of its $G_{\mathbb F(E)}$-grading over $E$, and let $q_j^\pm\colon B_j[\beta_j]\to B_j$ be the functors induced on the pushout by $(\id_{B_j},e_j^\pm)$.
\end{construction}

\begin{lemma}[Boundary excesses equal the lower-base degree]
\label{lem:cpd-excess-old-degree}
In the setting of \lk{construction.2.4.19}{Construction\nobreakspace 2.4.19\null } with $n\geq2$, fix $1\leq j<n$.
There is an equivalence $D_{j+1}\simeq Q_j$ over $E$ and over both $j$-faces (identifying $x\mapsto x\sigma_j^\pm$ with $q_j^\pm$) carrying $\gamma_{\beta_{j+1}}$ to the generator map $E\to Q_j$.
Moreover, $N_j(B_j[\beta_j])$ carries a natural grading $N_j(B_j[\beta_j])\to G_{\mathbb F(E)}\times G_{\N}$ whose second component restricts on $Q_j$ to a map $b_j\colon Q_j\to\N$ such that:
\begin{enumerate}[label=\textup{(\roman*)}]
  \item\ilb{item:cpd-excess-old-degree-zero}
    the zero fibre $Q_j\times_{\N}\{0\}$ along $b_j$ is equivalent to $D_j$ over $E$ and all lower faces;
  \item\ilb{item:cpd-excess-old-degree-formula}
    for every $x\in D_{j+1}\simeq Q_j$, $\deg_j(x\sigma_j^-)-\deg_j(e_j^-(\ell_{j+1}(x)))=\deg_j(x\sigma_j^+)-\deg_j(e_j^+(\ell_{j+1}(x)))=b_j(x)\geq0$.
\end{enumerate}
\end{lemma}
\begin{proof}[prf:cpd-excess-old-degree]
Write $\widetilde W_j=N_j^{\mathrm{pw}}(B_j,\beta_j)$.
By \lk{theorem.2.3.22}{Theorem\nobreakspace 2.3.22\null }, $N_j(B_j[\beta_j])\simeq\Lseg_j\cdots\Lseg_1\widetilde W_j$.

\emph{Step~1: identification $D_{j+1}\simeq Q_j$.}
Apply \lk{theorem.2.4.13}{Theorem\nobreakspace 2.4.13\null } in dimension $d=j+1$ to the base $B_j\in\Catn{j}$ and the attaching map $\beta_{j+1}$, so that $B_j[\beta_{j+1}]=A_{j+1}$.
The restriction of $\beta_{j+1}$ to $\partial c_j$ is $\beta_j$ (\lk{construction.2.4.19}{Construction\nobreakspace 2.4.19\null }), so $B_j^{(1)}=B_j[\beta_j]$ (\lk{notation.2.4.11}{Notation\nobreakspace 2.4.11\null }).
Put $W=N_{j+1}^{\mathrm{pw}}(B_j,\beta_{j+1})$.
Since $[1]$ has a unique cut, the $m_{j+1}=1$ slice of $W$ is $\widetilde W_j$ with its grading (\lk{construction.2.3.20}{Construction\nobreakspace 2.3.20\null }).
Hence $(\Lseg_j\cdots\Lseg_1W)_{-,1}\simeq N_j(B_j[\beta_j])$ over $G_{\mathbb F(E)}$ and $V_{1,\deg=1}\simeq Q_j$ (\lk{lemma.2.4.12}{Lemma\nobreakspace 2.4.12\null }).
The cofaces $[0]\to[1]$ with images $0$ and $1$ fix $B_j$ and restrict the attached globe along its minus and plus hemispheres, which agree on the boundary (\lk{section*.179}{Theorem\nobreakspace 2.4.13\null \nobreakspace\textup{{\textup  {(b)}}\null }}(1), \lk{lemma.2.3.18}{Lemma\nobreakspace 2.3.18\null }).
Thus the faces $d_1,d_0\colon V_1\to V_0=\Map(c_j,B_j)$ are $\Map(c_j,q_j^-)$ and $\Map(c_j,q_j^+)$.
The degree-one case of \lk{section*.180}{Theorem\nobreakspace 2.4.13\null \nobreakspace\textup{{\textup  {(c)}}\null }}(2) therefore gives a natural equivalence $Q_j\simeq D_{j+1}$ over $E$ and both $j$-faces (identifying $q_j^\pm$ with $x\mapsto x\sigma_j^\pm$), and by \lk{section*.180}{\textup{{\textup  {(c)}}\null }}(1) it carries the generator map $E\to Q_j$ to $\gamma_{\beta_{j+1}}$.

\emph{Step~2: proof of~\lk{section*.188}{\textup{{\textup  {(i)}}\null }}.}
Let $\rho_j\colon N_jB_j\to G_{\N}$ be the $G_{\N}$-grading of $B_j=B_{j-1}[\partial_j]$ (\lk{lemma.2.3.21}{Lemma\nobreakspace 2.3.21\null }, \lk{theorem.2.3.22}{Theorem\nobreakspace 2.3.22\null }), and define $\widetilde\rho_j\colon\widetilde W_j\to G_{\mathbb F(E)}\times G_{\N}$ by $(0,\rho_j)$ on $N_jB_j$ and by sending $e\in E$ in the $\mathbf s$-summand to the singleton $e$ at $\mathbf s$ in $G_{\mathbb F(E)}$ and $0$ in $G_{\N}$.
Its pullback along $\id\times0\colon G_{\mathbb F(E)}\to G_{\mathbb F(E)}\times G_{\N}$ (which is cartesian on necklaces in all $j$ directions by \lk{lemma.2.3.8}{Lemma\nobreakspace 2.3.8\null } and \lk{lemma.2.3.9}{Lemma\nobreakspace 2.3.9\null }) is the pointwise attachment $N_j^{\mathrm{pw}}(B_{j-1},\beta_j)$ for $A_j$.
Applying \lk{section*.132}{Lemma\nobreakspace 2.2.9\null \nobreakspace\textup{{\textup  {(ii)}}\null }} across $\Lseg_1,\ldots,\Lseg_j$ gives the pullback square
\[
  \dg{42}{119.93134pt}{27.51387pt}{27.95956pt}
\]
Evaluating at $1^j$ on the $\mathbb F(E)$-degree-one fibre gives $D_j\simeq Q_j\times_{\N}\{0\}$ over $E$ and all lower faces, where $b_j\colon Q_j\to\N$ is the restriction of the $G_{\N}$-component.

\emph{Step~3: proof of~\lk{section*.189}{\textup{{\textup  {(ii)}}\null }}.}
Consider the commutative-monoid homomorphism
\[
  s_j^\pm\colon\mathbb F(E)\times\N\longrightarrow\N,
  \qquad
  ([e_1,\ldots,e_r],b)\longmapsto b+\sum_a\deg_j\bigl(e_j^\pm(e_a)\bigr).
\]
Let $\eta_j\colon\widetilde W_j\to N_j(B_j[\beta_j])$ be the canonical map, and let $\bar\rho_j\colon N_j(B_j[\beta_j])\to G_{\mathbb F(E)}\times G_{\N}$ be the extension of $\widetilde\rho_j$ along $\eta_j$ from Step~2.
On the pushout $\widetilde W_j=N_jB_j\amalg_{E\times N_j\partial c_j}(E\times N_jc_j)$, the composites $G_{s_j^\pm}\circ\widetilde\rho_j$ and $\rho_j\circ N_jq_j^\pm\circ\eta_j$ agree on $N_jB_j$ (both equal $\rho_j$) and on $E\times N_jc_j$ (both correspond in $\Map_{\Spa}(E,\Map(c_j,\Bdeloop{j}\N))\simeq\Map_{\Spa}(E,\N)$ to $e\mapsto\deg_j(e_j^\pm(e))$).
Moreover, the overlap mapping space
\[
  \Map(E\times N_j\partial c_j,G_{\N})\simeq\Map_{\Spa}\bigl(E,\Map(\partial c_j,\Bdeloop{j}\N)\bigr)
\]
is contractible (\lk{section*.139}{Lemma\nobreakspace 2.3.12\null \nobreakspace\textup{{\textup  {(i)}}\null }}, \lk{section*.71}{Lemma\nobreakspace 1.1.29\null \nobreakspace\textup{{\textup  {(ii)}}\null }}, \lk{section*.72}{Lemma\nobreakspace 1.1.29\null \nobreakspace\textup{{\textup  {(iii)}}\null }}).
Hence $G_{s_j^\pm}\circ\widetilde\rho_j\simeq\rho_j\circ N_jq_j^\pm\circ\eta_j$.
Since $G_{\N}$ is Segal in all $j$ directions (\lk{lemma.2.3.8}{Lemma\nobreakspace 2.3.8\null }, \lk{lemma.2.3.9}{Lemma\nobreakspace 2.3.9\null }), restriction along $\eta_j$ is an equivalence on maps into it (\lk{theorem.2.3.22}{Theorem\nobreakspace 2.3.22\null }), so $G_{s_j^\pm}\circ\bar\rho_j\simeq\rho_j\circ N_jq_j^\pm$.
Evaluating at $1^j$ on $Q_j\simeq D_{j+1}$ gives
\[
  \deg_j\bigl(q_j^\pm(x)\bigr)=b_j(x)+\deg_j\bigl(e_j^\pm(\ell_{j+1}(x))\bigr).
\]
Since $q_j^\pm(x)\simeq x\sigma_j^\pm$, we obtain $\deg_j(x\sigma_j^\pm)-\deg_j(e_j^\pm(\ell_{j+1}(x)))=b_j(x)\geq0$.
\end{proof}

\needspace{5\baselineskip}
\begin{lemma}[Generators of a free attachment over a free base form a union of components]
\label{lem:cpd-generators-mono}
In the setting of \lk{notation.2.4.18}{Notation\nobreakspace 2.4.18\null }:
\begin{enumerate}[label=\textup{(\roman*)}]
  \item\ilb{item:cpd-generators-mono-nonnegativity-first-nonzero-degree-difference}
    For every $1\leq j<n$ and every $x\in\Map(c_n,B[\pi])_{\deg=1}$, if $\delta_{j'}^-(x)=\delta_{j'}^+(x)=0$ for all $j<j'<n$, then $\delta_j^-(x)=\delta_j^+(x)\geq0$.
  \item\ilb{item:cpd-generators-mono-generator-map-monomorphism}
    The generator map $\gamma_\pi\colon E\to\Map(c_n,B[\pi])$ is an equivalence onto the union of components of $\Map(c_n,B[\pi])_{\deg=1}$ where $\delta_j^\pm=0$ for all $1\leq j<n$.
\end{enumerate}
\end{lemma}
\begin{proof}[prf:cpd-generators-mono]
In the notation of \lk{construction.2.4.19}{Construction\nobreakspace 2.4.19\null }, we have $D_n=\Map(c_n,B[\pi])_{\deg=1}$ and $e_j^\pm(e)\simeq\gamma_\pi(e)\sigma_j^\pm$ for $0\leq j<n$.
For $d=1$, the base $B_0\in\Catn{0}$, and the attaching map $\beta_1$, the expanded attachment $B_0^{(1)}=B_0\amalg E$ has degree-one part $E$, with faces $e_0^\pm$ by the generator rule of \lk{section*.179}{Theorem\nobreakspace 2.4.13\null \nobreakspace\textup{{\textup  {(b)}}\null }}(1); so the degree-one case of \lk{section*.180}{Theorem\nobreakspace 2.4.13\null \nobreakspace\textup{{\textup  {(c)}}\null }}(2) gives $D_1\simeq E$ over $E$ and $e_0^\pm$, carrying $\gamma_{\beta_1}$ to $\id_E$ by \lk{section*.180}{\textup{{\textup  {(c)}}\null }}(1).
When $n=1$,~\lk{section*.191}{\textup{{\textup  {(i)}}\null }} is vacuous and $D_1\simeq E$ proves~\lk{section*.192}{\textup{{\textup  {(ii)}}\null }}; assume $n\geq2$.

We prove by descending induction on $r=n,n-1,\ldots,1$ that the union of components of $D_n$ on which $\delta_{j'}^\pm=0$ for all $r\leq j'<n$ identifies, compatibly with $\ell_n$ and all faces of dimension less than $r$, with $D_r$ (carrying $\gamma_\pi$ to $\gamma_{\beta_r}$).
For $r=n$, the condition is vacuous and the space is $D_n$.
Suppose the claim holds for $r=j+1$ with $1\leq j<n$.
Then every $x\in D_n$ with $\delta_{j'}^\pm(x)=0$ for all $j<j'<n$ corresponds to a point of $D_{j+1}\simeq Q_j$ with the same label $\ell_n(x)=\ell_{j+1}(x)$ and the same $j$-faces $x\sigma_j^\pm$.
By \lk{section*.189}{Lemma\nobreakspace 2.4.20\null \nobreakspace\textup{{\textup  {(ii)}}\null }}, we obtain $\delta_j^-(x)=\delta_j^+(x)=b_j(x)\geq0$, which proves~\lk{section*.191}{\textup{{\textup  {(i)}}\null }} at $j$.
Furthermore, by \lk{section*.188}{Lemma\nobreakspace 2.4.20\null \nobreakspace\textup{{\textup  {(i)}}\null }}, the locus where $\delta_j^\pm=b_j=0$ is $Q_j\times_{\N}\{0\}\simeq D_j$ over $E$ and all faces of dimension less than $j$ (because $N_jA_j\to N_j(B_j[\beta_j])$ restricts below dimension $j$ to the equivalence $B_{j-1}\xrightarrow{\simeq}(B_j)_{\leq j-1}$ of \lk{corollary.2.3.24}{Corollary\nobreakspace 2.3.24\null }).
This completes the induction.

At $r=1$, the union of components of $D_n$ where $\delta_j^\pm=0$ for all $1\leq j<n$ is identified via $\ell_n$ with $D_1\simeq E$.
Since $\delta_j^\pm(\gamma_\pi(e))=0$ and $\ell_n\circ\gamma_\pi\simeq\id_E$, $\gamma_\pi$ is inverse to this restriction of $\ell_n$, proving~\lk{section*.192}{\textup{{\textup  {(ii)}}\null }}.
\end{proof}

\begin{corollary}[The generator map is a monomorphism]
\label{cor:cpd-generator-map-mono}
In the setting of \lk{notation.2.4.18}{Notation\nobreakspace 2.4.18\null }, the generator map $\gamma_\pi\colon E\to\Map(c_n,B[\pi])$ is a monomorphism of spaces.
\end{corollary}
\begin{proof}[prf:cpd-generator-map-mono]
By \lk{section*.192}{Lemma\nobreakspace 2.4.21\null \nobreakspace\textup{{\textup  {(ii)}}\null }}, $\gamma_\pi$ is an equivalence onto a union of components of $\Map(c_n,B[\pi])$, hence a monomorphism of spaces by \lk{lemma.1.1.5}{Lemma\nobreakspace 1.1.5\null }.
\end{proof}

\section{Degrees and primitive cells}\label{sec:cpd-generators}

Generators of a computad $X$ are recognized in $\Free X$ as its primitive cells (\lk{proposition.2.5.3}{Proposition\nobreakspace 2.5.3\null }).
The proof uses the degree of a cell (\lk{lemma.2.4.14}{Lemma\nobreakspace 2.4.14\null }, \lk{lemma.2.4.16}{Lemma\nobreakspace 2.4.16\null }).

\begin{lemma}[Degree zero]
\label{lem:mol-degree-zero}
Assume \lk{hypothesis.2.3.2}{Hypothesis\nobreakspace 2.3.2\null } with $B\in\Catn{n-1}$.
An $n$-cell $x\in\Map(c_n,B[\pi])$ satisfies $\deg_n(x)=0$ (\lk{definition.2.4.15}{Definition\nobreakspace 2.4.15\null }) if and only if $x\in\im(\walkingid^*)$.
\end{lemma}
\begin{proof}[prf:mol-degree-zero]
By \lk{section*.185}{Lemma\nobreakspace 2.4.16\null \nobreakspace\textup{{\textup  {(ii)}}\null }}, $\deg_n$ is the $1^n$-component of the $G_{\N}$-grading of \lk{lemma.2.3.21}{Lemma\nobreakspace 2.3.21\null }, whose zero fibre is $N_nB$.
At $1^n$, $\{x:\deg_n(x)=0\}\simeq(\mathrm{in}_B)_*\Map(c_n,B)=\walkingid^*\Map(c_{n-1},B[\pi])=\im(\walkingid^*)$ by \lk{lemma.1.1.32}{Lemma\nobreakspace 1.1.32\null } and \lk{corollary.2.3.24}{Corollary\nobreakspace 2.3.24\null }.
\end{proof}

\begin{definition}[Primitive cells]
\label{def:mol-primitive}
Let $n\geq0$ and let $C\in\Catn{n}$.
Every $0$-cell of $C$ is \emph{primitive}.
For $1\leq k\leq n$, a $k$-cell $x\in\Map(c_k,C)$ is \emph{primitive} if $x\notin\im(\walkingid^*)$ and, for every $0\leq i<k$ and every decomposition $x\simeq z\circ_iy$, at least one of $y,z$ lies in the image of $(\walkingid^{k-i})^*\colon\Map(c_i,C)\to\Map(c_k,C)$.
\end{definition}

\begin{proposition}[Generators are the primitive cells]
\label{prop:mol-primitive-generators}
For $X\in\Cpd_n$, the generator map $\gamma_X\colon\Gen_n(X)\to\Map(c_n,\Free X)$ (\lk{definition.2.1.8}{Definition\nobreakspace 2.1.8\null }) is a monomorphism onto the union of the components of primitive $n$-cells of $\Free X$ (\lk{definition.2.5.2}{Definition\nobreakspace 2.5.2\null }).
\end{proposition}
\begin{proof}[prf:mol-primitive-generators]
For $n=0$, $\Free=\id_{\Spa}$ and $\gamma_X=\id_X$; assume $n\geq1$.

\emph{Step~1: generators are primitive.}
A generator $x=\gamma_X(e)$ has $\deg_n(x)=1$, so $x\notin\im(\walkingid^*)$ (\lk{lemma.2.5.1}{Lemma\nobreakspace 2.5.1\null }).
Suppose $x\simeq z\circ_iy$ with $0\leq i<n$.
By additivity of the $G_{\mathbb F(\Gen_n(X))}$-grading (\lk{lemma.2.3.21}{Lemma\nobreakspace 2.3.21\null }, \lk{theorem.2.3.22}{Theorem\nobreakspace 2.3.22\null }), one factor $v$ has $\deg_n(v)=1$ and the other factor $u$ has $\deg_n(u)=0$.
Thus $u$ has grading $0$ and $u\simeq\walkingid^*u_{n-1}$ (\lk{lemma.2.5.1}{Lemma\nobreakspace 2.5.1\null }), while the label map of \lk{notation.2.4.18}{Notation\nobreakspace 2.4.18\null } satisfies $\ell_n(v)\simeq e$ by additivity of the $\mathbb F(\Gen_n(X))$-grading.
If $i=n-1$, this is the required identity factor.
Assume now that $i<n-1$; we show by descending induction on $r=n-1,\ldots,i+1$ that $u\simeq(\walkingid^{n-r+1})^*u_{r-1}$ and $\delta_{r'}^\pm(v)=0$ for all $r\leq r'<n$ (\lk{notation.2.4.18}{Notation\nobreakspace 2.4.18\null }).
At step $r$, the inductive hypothesis supplies $u\simeq(\walkingid^{n-r})^*u_r$ and $\delta_{r'}^\pm(v)=0$ for all $r<r'<n$, so \lk{section*.191}{Lemma\nobreakspace 2.4.21\null \nobreakspace\textup{{\textup  {(i)}}\null }} gives $\delta_r^-(v)=\delta_r^+(v)\geq0$.
On the other hand, $u\sigma_r^\epsilon\simeq u_r$ (\lk{section*.64}{Proposition\nobreakspace 1.1.28\null \nobreakspace\textup{{\textup  {(iii)}}\null }\nobreakspace\textup{{\textup  {(b)}}\null }}), so \lk{section*.65}{Proposition\nobreakspace 1.1.28\null \nobreakspace\textup{{\textup  {(iii)}}\null }\nobreakspace\textup{{\textup  {(c)}}\null }} and additivity of $\deg_r$ on $X_{\leq r}$ (\lk{section*.184}{Lemma\nobreakspace 2.4.16\null \nobreakspace\textup{{\textup  {(i)}}\null }}, \lk{notation.2.4.17}{Notation\nobreakspace 2.4.17\null }) give $\deg_r(\gamma_X(e)\sigma_r^\epsilon)=\deg_r(v\sigma_r^\epsilon)+\deg_r(u_r)$.
Since $\ell_n(v)\simeq e$, this reads
\[
  0=\delta_r^\epsilon(v)+\deg_r(u_r).
\]
Thus $\delta_r^\pm(v)=0$ and $\deg_r(u_r)=0$, so \lk{lemma.2.5.1}{Lemma\nobreakspace 2.5.1\null } on $X_{\leq r}$ yields $u_r\simeq\walkingid^*u_{r-1}$ and $u\simeq(\walkingid^{n-r+1})^*u_{r-1}$.
At $r=i+1$, this gives $u\simeq(\walkingid^{n-i})^*u_i$.
Hence $x$ is primitive.

\emph{Step~2: primitive cells are generators.}
Let $U\subseteq\Map(c_n,\Free X)$ be the union of $\im(\walkingid^*)$, $\im(\gamma_X)$, and the components admitting a decomposition $z\circ_iy$ ($0\leq i<n$) with neither factor in $\im((\walkingid^{n-i})^*)$.
For every composable pair $(y,z)$ in $U$ in direction $i$, either neither factor lies in $\im((\walkingid^{n-i})^*)$ or $z\circ_iy$ is equivalent to one factor (\lk{lemma.1.1.33}{Lemma\nobreakspace 1.1.33\null }); hence $U=\Map(c_n,\Free X)$ by \lk{proposition.2.3.26}{Proposition\nobreakspace 2.3.26\null }.
Every primitive $n$-cell therefore lies in $\im(\gamma_X)$, and \lk{corollary.2.4.22}{Corollary\nobreakspace 2.4.22\null } makes $\gamma_X$ a monomorphism onto this union of components.
\end{proof}

\begin{lemma}[Inert functors and primitive cells]
\label{lem:mol-conduche-primitive}
An inert functor $f\colon C\inertto D$ in $\Catn{n}$ preserves and reflects primitive $k$-cells (\lk{definition.2.5.2}{Definition\nobreakspace 2.5.2\null }) for every $0\leq k\leq n$.
\end{lemma}
\begin{proof}[prf:mol-conduche-primitive]
Every $0$-cell is primitive by \lk{definition.2.5.2}{Definition\nobreakspace 2.5.2\null }.
Fix $1\leq k\leq n$.
For every $0\leq i<k$, the map $\walkingid^{k-i}\colon c_k\actto c_i$ is active (\lk{section*.91}{Corollary\nobreakspace 1.2.16\null \nobreakspace\textup{{\textup  {(ii)}}\null }}), so orthogonality against $f$ (\lk{definition.1.2.13}{Definition\nobreakspace 1.2.13\null }, \lk{lemma.1.2.10}{Lemma\nobreakspace 1.2.10\null }) shows that $f_*$ preserves and reflects membership in $\im((\walkingid^{k-i})^*)$.

Suppose first that $x\in\Map(c_k,C)$ is primitive.
Then $x\notin\im(\walkingid^*)$ implies $f_*(x)\notin\im(\walkingid^*)$.
Let $0\leq i<k$ and let $f_*(x)\simeq z'\circ_iy'$ be a decomposition in $D$.
Since $f$ is inert, cartesianness of \lk{equation.1.3}{Equation\nobreakspace 1.3\null } for $\nabla_{i,k}$ and $f$ (\lk{definition.1.2.11}{Definition\nobreakspace 1.2.11\null }, \lk{lemma.1.2.10}{Lemma\nobreakspace 1.2.10\null }) lifts this to a decomposition $x\simeq z\circ_iy$ in $C$ with $f_*(z)\simeq z'$ and $f_*(y)\simeq y'$.
Because $x$ is primitive, $y$ or $z$ lies in $\im((\walkingid^{k-i})^*)$, hence $y'$ or $z'$ lies in $\im((\walkingid^{k-i})^*)$.
Thus $f_*(x)$ is primitive.

Conversely, suppose that $f_*(x)$ is primitive.
Then $f_*(x)\notin\im(\walkingid^*)$ implies $x\notin\im(\walkingid^*)$.
Let $0\leq i<k$ and let $x\simeq z\circ_iy$ be a decomposition in $C$.
Applying $f_*$ gives $f_*(x)\simeq f_*(z)\circ_if_*(y)$, so by primitivity of $f_*(x)$, either $f_*(y)$ or $f_*(z)$ lies in $\im((\walkingid^{k-i})^*)$.
Reflecting along $f_*$ shows that $y$ or $z$ lies in $\im((\walkingid^{k-i})^*)$, so $x$ is primitive.
\end{proof}

\section{Computads are free categories with inert functors}\label{sec:cpd-maps}

Inert functors between free categories are exactly the images under $\Free$ of computad maps (\lk{theorem.2.6.2}{Theorem\nobreakspace 2.6.2\null }).
Every inert functor into a free category has free domain (\lk{theorem.2.6.7}{Theorem\nobreakspace 2.6.7\null }).

\begin{lemma}[Computad maps are detected on generators; $\Free$ is conservative]
\label{lem:cpd-generator-detection}
A morphism $u\colon X\to Y$ in $\Cpd_n$ is an equivalence if and only if $\Gen_k(u)\colon\Gen_k(X)\to\Gen_k(Y)$ is an equivalence of spaces for every $0\leq k\leq n$.
Consequently, the functor $\Free\colon\Cpd_n\to\Catn{n}$ is conservative.
\end{lemma}
\begin{proof}[prf:cpd-generator-detection]
Necessity holds since each $\Gen_k$ is a functor (\lk{notation.2.1.4}{Notation\nobreakspace 2.1.4\null }).
Conversely, induct on $n$, starting with $\Cpd_0=\Spa$.
For $n\geq1$, $u_{\leq n-1}$ is an equivalence by induction, so $u_*$ induces equivalences on all three terms of \lk{equation.2.1}{Equation\nobreakspace 2.1\null } (\lk{lemma.2.1.3}{Lemma\nobreakspace 2.1.3\null }) and hence $\Map_{\Cpd_n}(T,X)\xrightarrow{\simeq}\Map_{\Cpd_n}(T,Y)$ for all $T\in\Cpd_n$, making $u$ an equivalence by Yoneda \cite[{Theorem~8.3.3.13, \href{https://kerodon.net/tag/03NJ}{Tag\nobreakspace 03NJ}}]{Lur18}.

Now suppose $\Free u$ is an equivalence.
Then $\Free(u_{\leq k})\simeq(\Free u)_{\leq k}$ is an equivalence for every $0\leq k\leq n$ (\lk{corollary.2.4.1}{Corollary\nobreakspace 2.4.1\null }), making $\Gen_0(u)=\Free(u_{\leq0})$ an equivalence.
For $1\leq k\leq n$, \lk{proposition.2.5.3}{Proposition\nobreakspace 2.5.3\null } identifies $\Gen_k(u)$ with the restriction of $\Map(c_k,\Free u_{\leq k})$ to primitive $k$-cells, which is therefore also an equivalence; hence $u$ is an equivalence.
\end{proof}

\begin{theorem}[Computad maps are inert functors]
\label{thm:past-synthesis-context-conduche}
For every $X,Y\in\Cpd_n$, the free functor induces a monomorphism of spaces
\[
  \Map_{\Cpd_n}(X,Y)\longrightarrow\Map(\Free X,\Free Y)
\]
whose image is the union of components of inert functors (\lk{definition.1.2.11}{Definition\nobreakspace 1.2.11\null }).
Consequently, $\Free$ induces an equivalence of $\infty$-categories
\[
  \Free\colon\Cpd_n\xrightarrow{\ \simeq\ }(\Free_n)^{\Inert}
\]
(\lk{definition.1.2.11}{Definition\nobreakspace 1.2.11\null }, \lk{definition.2.1.5}{Definition\nobreakspace 2.1.5\null }), and every equivalence between free categories lifts uniquely up to contractible choice to an equivalence of computads.
\end{theorem}
\begin{proof}[prf:past-synthesis-context-conduche]
Induct on $n$; for $n=0$, $\Free=\id_{\Spa}$ and every map of spaces is inert (\lk{section*.95}{Lemma\nobreakspace 1.2.17\null \nobreakspace\textup{{\textup  {(iii)}}\null }}).
For $n\geq1$, write $X=(X_{<n},E,\partial_n)$, $Y=(Y_{<n},H,\partial_n')$, $B=\Free X_{<n}$, and $B'=\Free Y_{<n}$.
Mapping the defining pushout of $\Free X$ into $\Free Y$ (\lk{corollary.2.3.24}{Corollary\nobreakspace 2.3.24\null }, \lk{section*.72}{Lemma\nobreakspace 1.1.29\null \nobreakspace\textup{{\textup  {(iii)}}\null }}) gives
\begin{equation}\label{eq:cpd-free-maps}
  \Map(\Free X,\Free Y)\simeq
  \Map(B,B')\mathop{\times}_{\Map(E,\Map(\partial c_n,B'))}\Map\bigl(E,\Map(c_n,\Free Y)\bigr).
\end{equation}
Comparing \lk{equation.2.1}{Equation\nobreakspace 2.1\null } (\lk{lemma.2.1.3}{Lemma\nobreakspace 2.1.3\null }) with \lk{equation.2.3}{Equation\nobreakspace 2.3\null }, $\Free$ is formed over $\id_{\Map(E,\Map(\partial c_n,B'))}$ from the two monomorphisms
\[
  \Map_{\Cpd_{n-1}}(X_{<n},Y_{<n})\longrightarrow\Map(B,B'),
  \qquad
  (\gamma_Y)_*\colon\Map(E,H)\longrightarrow\Map\bigl(E,\Map(c_n,\Free Y)\bigr)
\]
(by induction and \lk{corollary.2.4.22}{Corollary\nobreakspace 2.4.22\null }, respectively), so $\Free$ is a monomorphism on mapping spaces whose image consists of those $f\colon\Free X\to\Free Y$ with $f_{\leq n-1}\in\im(\Free)$ (under \lk{corollary.2.4.1}{Corollary\nobreakspace 2.4.1\null }) and $f_*\gamma_X\in\im((\gamma_Y)_*)$.

Let $g\colon X\to Y$ be a computad map.
By induction, $\Free(g_{<n})$ is inert in $\Catn{n-1}$, hence in $\Catn{n}$ (\lk{section*.94}{Lemma\nobreakspace 1.2.17\null \nobreakspace\textup{{\textup  {(ii)}}\null }}).
By \lk{theorem.2.3.25}{Theorem\nobreakspace 2.3.25\null }, applied to $\Free(g_{<n})$, $\Gen_n(g)$ and the boundary homotopy of $g$, the functor $\Free g$ is inert.
Conversely, if $f\colon\Free X\inertto\Free Y$ is inert, then $f_{\leq n-1}$ is inert (\lk{section*.93}{Lemma\nobreakspace 1.2.17\null \nobreakspace\textup{{\textup  {(i)}}\null }}), placing $f_{\leq n-1}\in\im(\Free)$ by \lk{corollary.2.4.1}{Corollary\nobreakspace 2.4.1\null } and induction, while \lk{lemma.2.5.4}{Lemma\nobreakspace 2.5.4\null } and \lk{proposition.2.5.3}{Proposition\nobreakspace 2.5.3\null } place $f_*\gamma_X\in\im((\gamma_Y)_*)$; hence $f\in\im(\Free)$.
Inert functors contain all equivalences and are closed under composition (\lk{section*.84}{Proposition\nobreakspace 1.2.15\null \nobreakspace\textup{{\textup  {(ii)}}\null }}), forming the wide subcategory $(\Free_n)^{\Inert}$.
Hence $\Free\colon\Cpd_n\to(\Free_n)^{\Inert}$ is fully faithful and essentially surjective, and therefore an equivalence.
In particular, passing to maximal subgroupoids shows that every equivalence between free categories lifts uniquely up to contractible choice to an equivalence of computads.
\end{proof}

\begin{corollary}[Free categories have contractible spaces of presentations]
\label{cor:cpd-structure-unique}
For every $C\in\Free_n$, the space of pairs $(X,\Free X\simeq C)$ with $X\in\Cpd_n$ is contractible.
\end{corollary}
\begin{proof}[prf:cpd-structure-unique]
The space of pairs $(X,\Free X\simeq C)$ is the fibre over $C$ of the equivalence $\Cpd_n^{\simeq}\xrightarrow{\simeq}\Free_n^{\simeq}$ induced by \lk{theorem.2.6.2}{Theorem\nobreakspace 2.6.2\null }.
\end{proof}

\begin{notation}[Generating computads]
\label{not:cpd-generating-computad}
Write $\Gen\colon(\Free_n)^{\Inert}\xrightarrow{\simeq}\Cpd_n$ for the inverse of $\Free$ in \lk{theorem.2.6.2}{Theorem\nobreakspace 2.6.2\null }, call $\Gen(C)$ the \emph{generating computad} of $C\in\Free_n$, put $\Gen_k(C)=\Gen_k(\Gen(C))$ ($0\leq k\leq n$), and for an inert functor $j\colon C\inertto D$ in $\Free_n$ write $\Gen(j)\colon\Gen(C)\to\Gen(D)$ for the corresponding computad map.
\end{notation}

\begin{definition}[$k$-discrete computads]
\label{def:cpd-k-discrete}
Let $n,k\geq0$.
A computad $X\in\Cpd_n$ is \emph{$k$-discrete} if $\Gen_j(X)$ is discrete ($0$-truncated) for every $k\leq j\leq n$; the condition is vacuous for $k>n$, and a $0$-discrete computad is called \emph{discrete}.
A free category $C\in\Free_n$ is \emph{$k$-discrete} (respectively \emph{discrete}) if its generating computad $\Gen(C)$ (\lk{notation.2.6.4}{Notation\nobreakspace 2.6.4\null }) is.
\end{definition}

\begin{lemma}[Cartesian generator loci]
\label{lem:r3-cartesian-generator-loci}
For a computad map $g\colon X\to Y$ in $\Cpd_n$ and $0\leq k\leq n$, the square
\[
  \dg{43}{191.26976pt}{29.47072pt}{29.47075pt}
\]
is cartesian, where the horizontal maps are the $k$-generator maps of \lk{definition.2.1.8}{Definition\nobreakspace 2.1.8\null }.
\end{lemma}
\begin{proof}[prf:r3-cartesian-generator-loci]
For $k=0$, the horizontal maps are equivalences (\lk{corollary.2.4.1}{Corollary\nobreakspace 2.4.1\null }).
For $1\leq k\leq n$, \lk{corollary.2.4.1}{Corollary\nobreakspace 2.4.1\null } and \lk{proposition.2.5.3}{Proposition\nobreakspace 2.5.3\null } on $X_{\leq k},Y_{\leq k}$ identify the horizontal maps with monomorphisms onto primitive $k$-cell components, which the inert functor $\Free g$ (\lk{theorem.2.6.2}{Theorem\nobreakspace 2.6.2\null }) preserves and reflects (\lk{lemma.2.5.4}{Lemma\nobreakspace 2.5.4\null }).
\end{proof}

\begin{theorem}[Freeness of inert domains]
\label{thm:cpd-right-source-free}
Let $n\geq0$, let $C\in\Free_n$, and let $p\colon R\inertto C$ be an inert functor in $\Catn{n}$.
Then $R\in\Free_n$, and for every presentation $C\simeq\Free X$ with $X\in\Cpd_n$, the composite $R\inertto C\simeq\Free X$ lies in the essential image of $\Free$.
\end{theorem}
\begin{proof}[prf:cpd-right-source-free]
Replacing $p$ by its composite with $C\simeq\Free X$ (\lk{section*.84}{Proposition\nobreakspace 1.2.15\null \nobreakspace\textup{{\textup  {(ii)}}\null }}), assume $C=\Free X$; once $R\in\Free_n$, \lk{theorem.2.6.2}{Theorem\nobreakspace 2.6.2\null } gives the second claim.
Induct on $n$, the case $n=0$ being $\Free=\id_{\Spa}$.
Assume $n\geq1$, write $X=(X_{<n},\Gen_n(X),\partial_n)$, and identify $(\Free X)_{\leq n-1}\simeq\Free X_{<n}$ with counit $\varepsilon_X=\Free(X_{<n}\to X)$ (\lk{corollary.2.4.1}{Corollary\nobreakspace 2.4.1\null }).

\emph{Step~1: lower truncation and candidate computad.}
Since the map
\[
  p_{\leq n-1}\colon R_{\leq n-1}\inertto\Free X_{<n}
\]
is inert (\lk{section*.93}{Lemma\nobreakspace 1.2.17\null \nobreakspace\textup{{\textup  {(i)}}\null }}), induction and \lk{theorem.2.6.2}{Theorem\nobreakspace 2.6.2\null } give $Y_{<n}\in\Cpd_{n-1}$, $h_{<n}\colon Y_{<n}\to X_{<n}$, and an equivalence $v\colon\Free Y_{<n}\xrightarrow{\simeq}R_{\leq n-1}$ with $p_{\leq n-1}v\simeq\Free h_{<n}$.
Let
\[
  e_R\colon\Free Y_{<n}\xrightarrow{v}R_{\leq n-1}\longrightarrow R
\]
be $v$ followed by the counit, so $pe_R\simeq\varepsilon_X\circ\Free h_{<n}$ and $(e_R)_*\colon\Map(T,\Free Y_{<n})\xrightarrow{\simeq}\Map(T,R)$ for all $T\in\Catn{n-1}$ (\lk{section*.72}{Lemma\nobreakspace 1.1.29\null \nobreakspace\textup{{\textup  {(iii)}}\null }}).
Form the pullback
\[
  \dg{44}{154.38394pt}{26.31938pt}{26.54013pt}
\]
Since $\partial c_n\in\Catn{n-1}$ (\lk{section*.71}{Lemma\nobreakspace 1.1.29\null \nobreakspace\textup{{\textup  {(ii)}}\null }}), $(e_R)_*$ lifts $\partial^*\pi_1$ to a map $\partial_Y\colon A\to\Map(\partial c_n,\Free Y_{<n})$ with $(e_R)_*\partial_Y\simeq\partial^*\pi_1$, where $\partial^*\colon\Map(c_n,-)\to\Map(\partial c_n,-)$.
Put $Y=(Y_{<n},A,\partial_Y)\in\Cpd_n$; the defining pushout of $\Free Y=(\Free Y_{<n})[\partial_Y]$ (\lk{definition.2.1.2}{Definition\nobreakspace 2.1.2\null }) induces $\varphi\colon\Free Y\to R$ with $\varphi\circ\Free(Y_{<n}\to Y)\simeq e_R$ and $\varphi_*\gamma_Y\simeq\pi_1$.

\emph{Step~2: $\varphi$ is an equivalence on $\Map(T,-)$ for every $T\in\Catn{n-1}$.}
Over $\Free X$, the two attaching maps $(\Free h_{<n})_*\partial_Y$ and $\partial_n\pi_2$ agree: both are the boundary of $p_*\pi_1\simeq\gamma_X\pi_2$.
Since $\partial c_n$ is lower-dimensional, the counit $\varepsilon_X$ induces an equivalence on maps from $\partial c_n$ by \lk{section*.72}{Lemma\nobreakspace 1.1.29\null \nobreakspace\textup{{\textup  {(iii)}}\null }}.
The resulting boundary identification defines $h=(h_{<n},\pi_2)\colon Y\to X$ by \lk{equation.2.1}{Equation\nobreakspace 2.1\null } (\lk{lemma.2.1.3}{Lemma\nobreakspace 2.1.3\null }), and the defining pushout yields the commutative comparison diagram
\[
  \dg{45}{218.59613pt}{27.62442pt}{24.22314pt}
\]
where $q=p\varphi\simeq\Free h$ is inert by \lk{theorem.2.6.2}{Theorem\nobreakspace 2.6.2\null }.
For every $T\in\Catn{n-1}$, both $\Free(Y_{<n}\to Y)_*$ (\lk{corollary.2.3.24}{Corollary\nobreakspace 2.3.24\null }, \lk{section*.72}{Lemma\nobreakspace 1.1.29\null \nobreakspace\textup{{\textup  {(iii)}}\null }}) and $(e_R)_*$ are equivalences on $\Map(T,-)$, so
\[
  \varphi_*\colon\Map(T,\Free Y)\longrightarrow\Map(T,R)
\]
is an equivalence over $\Map(T,\Free X)$.

\emph{Step~3: $\varphi$ is an equivalence on $n$-cells.}
Let $U\subseteq\Map(c_n,\Free X)$ be the union of components of $z$ where $\varphi_*\colon\fib_z(q_*)\to\fib_z(p_*)$ is an equivalence.
Over $\Gen_n(X)$, the top-cell pullback for $q\simeq\Free h$ is $\Gen_n(Y)=A$ by \lk{lemma.2.6.6}{Lemma\nobreakspace 2.6.6\null }, and that for $p$ is $A$ by construction.
Under these identifications the comparison commutes with $\pi_1$ because $\varphi_*\gamma_Y\simeq\pi_1$, and is homotopic to the identity because $\pi_1$ is the pullback of the monomorphism $\gamma_X$ (\lk{corollary.2.4.22}{Corollary\nobreakspace 2.4.22\null }); thus $\gamma_X(\Gen_n(X))\subseteq U$.
Since $q$ and $p$ are inert, \lk{definition.1.2.11}{Definition\nobreakspace 1.2.11\null } and \lk{lemma.1.2.10}{Lemma\nobreakspace 1.2.10\null } for $\walkingid$ and $\nabla_{i,n}$ ($0\leq i<n$, \lk{section*.50}{Proposition\nobreakspace 1.1.21\null \nobreakspace\textup{{\textup  {(i)}}\null }}) give for $r\in\{q,p\}$
\[
  \fib_{\walkingid^*t}(r_*)\simeq\fib_t\bigl(\Map(c_{n-1},r)\bigr),
  \qquad
  \fib_{z_2\circ_iz_1}(r_*)\simeq\fib_{z_1}(r_*)\mathop{\times}_{\fib_y(\Map(c_i,r))}\fib_{z_2}(r_*)
\]
for every $t\in\Map(c_{n-1},\Free X)$ and every composable pair $(z_1,z_2,\theta)$ with $z_1,z_2\in U$, where $y=z_1\sigma_i^+$ and $\theta\colon z_1\sigma_i^+\simeq z_2\sigma_i^-$ identifies the two $i$-faces.
By Step~2 at $T=c_{n-1}$ and $T=c_i$, this places $\walkingid^*\Map(c_{n-1},\Free X)\subseteq U$ and $z_2\circ_iz_1\in U$.
Hence $U=\Map(c_n,\Free X)$ by \lk{proposition.2.3.26}{Proposition\nobreakspace 2.3.26\null }, making $\varphi_*\colon\Map(c_n,\Free Y)\to\Map(c_n,R)$ a fibrewise equivalence and therefore an equivalence \cite[{Corollary~5.1.6.4, \href{https://kerodon.net/tag/01VE}{Tag\nobreakspace 01VE}}]{Lur18}.
Together with Step~2 for $T=c_k$ ($0\leq k<n$) and \lk{section*.3079}{Theorem\nobreakspace A.3.8\null \nobreakspace\textup{{\textup  {(iii)}}\null }}, $\varphi\colon\Free Y\xrightarrow{\simeq}R$ is an equivalence.
\end{proof}

\begin{corollary}[Supports of functors into free categories are free]
\label{cor:cpd-free-factorization}
Let $n\geq0$.
For every functor $f\colon D\to C$ in $\Catn{n}$ with $C\in\Free_n$, we have $\Supp(f)\in\Free_n$ (\lk{definition.1.3.1}{Definition\nobreakspace 1.3.1\null }); hence $(\Act,\Inert)$ restricts to a factorization system on $\Free_n$.
\end{corollary}
\begin{proof}[prf:cpd-free-factorization]
In a support $D\xactto[s_f]\Supp(f)\xinertto[j_f]C$, $j_f$ is inert, so $\Supp(f)\in\Free_n$ by \lk{theorem.2.6.7}{Theorem\nobreakspace 2.6.7\null }.
Because $\Free_n\hookrightarrow\Catn{n}$ is full, $(\Act,\Inert)$ restricts to a factorization system on $\Free_n$ (\lk{proposition.1.2.15}{Proposition\nobreakspace 1.2.15\null }, \cite[{Definition~9.6.8.1, \href{https://kerodon.net/tag/04PD}{Tag\nobreakspace 04PD}}]{Lur18}).
\end{proof}

\begin{corollary}[Free categories are independent of the ambient dimension]
\label{cor:cpd-free-dimension}
Let $0\leq m\leq n$.
An object of $\Catn{m}$ lies in $\Free_m$ if and only if it lies in $\Free_n$.
For every $C\in\Free_n$, we have $C_{\leq m}\in\Free_m$ and the counit $b_m\colon C_{\leq m}\inertto C$ is inert.
\end{corollary}
\begin{proof}[prf:cpd-free-dimension]
Empty-generator extension (\lk{lemma.2.1.7}{Lemma\nobreakspace 2.1.7\null }) places every object of $\Free_m$ in both $\Free_n$ and $\Catn{m}$.
Conversely, every object $C\simeq\Free X$ of $\Free_n$ that lies in $\Catn{m}$ satisfies $C\simeq C_{\leq m}\simeq\Free(X_{\leq m})$ (\lk{section*.72}{Lemma\nobreakspace 1.1.29\null \nobreakspace\textup{{\textup  {(iii)}}\null }}, \lk{corollary.2.4.1}{Corollary\nobreakspace 2.4.1\null }), hence lies in $\Free_m$.
For $C\simeq\Free X\in\Free_n$, \lk{corollary.2.4.1}{Corollary\nobreakspace 2.4.1\null } gives $C_{\leq m}\in\Free_m$ and $b_m\simeq\Free(X_{\leq m}\to X)$, which is inert by \lk{theorem.2.6.2}{Theorem\nobreakspace 2.6.2\null } and \lk{section*.84}{Proposition\nobreakspace 1.2.15\null \nobreakspace\textup{{\textup  {(ii)}}\null }}.
\end{proof}

\begin{corollary}[Supports commute with truncation]
\label{cor:cpd-support-truncation}
Let $0\leq m\leq n$, let $D\in\Catn{m}$, let $C\in\Free_n$, and let $f\colon D\to C$ be a functor in $\Catn{n}$.
If $D\xactto[a]\Supp(f_{\leq m})\xinertto[r]C_{\leq m}$ is a support of $f_{\leq m}$ in $\Catn{m}$ under $D\simeq D_{\leq m}$, then
\[
  D\xactto[a]\Supp(f_{\leq m})\xinertto[b_mr]C
\]
is a support of $f$ in $\Catn{n}$, where $b_m\colon C_{\leq m}\inertto C$ is the counit of \lk{corollary.2.6.9}{Corollary\nobreakspace 2.6.9\null }.
In particular, $\Supp(f)\simeq\Supp(f_{\leq m})\in\Free_m$ and $\Supp(f)_{\leq m}\simeq\Supp(f_{\leq m})$, naturally in $f$ with respect to the functorial supports of \lk{notation.1.3.2}{Notation\nobreakspace 1.3.2\null }.
\end{corollary}
\begin{proof}[prf:cpd-support-truncation]
The transpose $\bar f\colon D\to C_{\leq m}$ of $f$ satisfies $\bar f\simeq f_{\leq m}$ under $D\simeq D_{\leq m}$ (\lk{section*.72}{Lemma\nobreakspace 1.1.29\null \nobreakspace\textup{{\textup  {(iii)}}\null }}) and $b_m\bar f\simeq f$.
Given a support $D\xactto[a]S\xinertto[r]C_{\leq m}$ in $\Catn{m}$, we have $S\in\Free_m$ by \lk{corollary.2.6.8}{Corollary\nobreakspace 2.6.8\null }, $a$ is active in $\Catn{n}$ by \lk{section*.97}{Lemma\nobreakspace 1.2.18\null \nobreakspace\textup{{\textup  {(i)}}\null }}, and $b_mr$ is inert in $\Catn{n}$ by \lk{corollary.2.6.9}{Corollary\nobreakspace 2.6.9\null }, \lk{section*.94}{Lemma\nobreakspace 1.2.17\null \nobreakspace\textup{{\textup  {(ii)}}\null }}, and \lk{section*.84}{Proposition\nobreakspace 1.2.15\null \nobreakspace\textup{{\textup  {(ii)}}\null }}.
Since $(b_mr)a\simeq b_m\bar f\simeq f$, this gives a support of $f$ in $\Catn{n}$, yielding $\Supp(f)\simeq S\simeq\Supp(f_{\leq m})$ naturally in $f$ by \lk{section*.88}{Proposition\nobreakspace 1.2.15\null \nobreakspace\textup{{\textup  {(vi)}}\null }} and \lk{notation.1.3.2}{Notation\nobreakspace 1.3.2\null }.
\end{proof}

\begin{corollary}[Globular inclusions are inert]
\label{cor:cpd-globe-inclusions-inert}
Let $n\geq0$.
Every signed face inclusion $\sigma_i^\epsilon\colon c_i\inertto c_k$ ($0\leq i<k\leq n$) and every boundary inclusion $\partial c_k\inertto c_k$ ($0\leq k\leq n$) is inert.
\end{corollary}
\begin{proof}[prf:cpd-globe-inclusions-inert]
Every $\sigma_i^\epsilon$ and $\partial c_k\to c_k$ lies in the image of $\Free$ (\lk{lemma.2.1.9}{Lemma\nobreakspace 2.1.9\null }), hence is inert (\lk{theorem.2.6.2}{Theorem\nobreakspace 2.6.2\null }).
\end{proof}

\begin{corollary}[Computads over $X$ are inert functors over $\Free X$]
\label{cor:cpd-free-slices}
Let $n\geq0$ and let $X\in\Cpd_n$.
The free functor induces an equivalence of $\infty$-categories
\[
  \Free_{/X}\colon(\Cpd_n)_{/X}\xrightarrow{\ \simeq\ }(\Catn{n})^{\Inert}_{/\Free X},
  \qquad(Y,h)\longmapsto(\Free Y,\Free h).
\]
Under $\Free_{/X}$, an inert functor $p\colon R\inertto\Free X$ corresponds to a computad over $X$ with generator spaces
\[
  \Gen_j(R)\simeq\Map(c_j,R)\mathop{\times}_{\Map(c_j,\Free X)}\Gen_j(X)
  \qquad(0\leq j\leq n).
\]
\end{corollary}
\begin{proof}[prf:cpd-free-slices]
Slicing the equivalence of \lk{theorem.2.6.2}{Theorem\nobreakspace 2.6.2\null } gives $(\Cpd_n)_{/X}\xrightarrow{\simeq}((\Free_n)^{\Inert})_{/\Free X}$.
Consider the induced slice functor $((\Free_n)^{\Inert})_{/\Free X}\to(\Catn{n})^{\Inert}_{/\Free X}$.
It is essentially surjective because every inert $p\colon R\inertto\Free X$ has $R\in\Free_n$ (\lk{theorem.2.6.7}{Theorem\nobreakspace 2.6.7\null }).
For every pair of inert functors $p\colon R\inertto\Free X$ and $p'\colon R'\inertto\Free X$, composition and right cancellation (\lk{proposition.1.2.15}{Proposition\nobreakspace 1.2.15\null }\lk{section*.84}{\textup{{\textup  {(ii)}}\null }}, \lk{section*.86}{\textup{{\textup  {(iv)}}\null }}) imply that every $g\colon R\to R'$ with $p'g\simeq p$ is inert, giving equivalences on slice mapping-space fibres over inert targets; hence the slice functor is fully faithful and an equivalence.
The generator pullback formula is \lk{lemma.2.6.6}{Lemma\nobreakspace 2.6.6\null }.
\end{proof}

\begin{lemma}[Generators of an inert pullback]
\label{lem:cpd-inert-pullback-generators}
Let $n\geq0$, let $X\in\Cpd_n$, let $f\colon\Free X\to D$ be a functor, and let $q\colon Z\inertto D$ be an inert functor in $\Catn{n}$.
Form the pullback $R=\Free X\times_DZ$ with projections $p\colon R\to\Free X$ and $f'\colon R\to Z$.
\begin{enumerate}[label=\textup{(\roman*)}]
  \item\ilb{item:cpd-inert-pullback-generators-free}
    The projection $p$ is inert, and there are a computad $Y\in\Cpd_n$, a computad map $P\colon Y\to X$, and an equivalence $e\colon\Free Y\simeq R$ over $\Free X$ from $\Free P$ to $p$.
    The space of such triples $(Y,P,e)$ is contractible.
  \item\ilb{item:cpd-inert-pullback-generators-formula}
    For every $0\leq j\leq n$, the map
    \[
      \bigl(\Gen_j(P),\,f'_*\gamma_Y\bigr)\colon
      \Gen_j(Y)\longrightarrow\Gen_j(X)\mathop{\times}_{\Map(c_j,D)}\Map(c_j,Z)
    \]
    is an equivalence, where $\Gen_j(X)\to\Map(c_j,D)$ is $f_*\gamma_X$, the maps $\gamma$ are the generator maps of \lk{definition.2.1.8}{Definition\nobreakspace 2.1.8\null }, and $\Map(c_j,\Free Y)\simeq\Map(c_j,R)$.
  \item\ilb{item:cpd-inert-pullback-generators-mono}
    If $q$ is a monomorphism, then so is $p$.
\end{enumerate}
\end{lemma}
\begin{proof}[prf:cpd-inert-pullback-generators]
Inert functors are stable under base change (\lk{section*.85}{Proposition\nobreakspace 1.2.15\null \nobreakspace\textup{{\textup  {(iii)}}\null }}), so $p$ is inert.
By \lk{theorem.2.6.7}{Theorem\nobreakspace 2.6.7\null }, $R\in\Free_n$ and $p\simeq\Free P$ for a computad map $P\colon Y\to X$.
The space of triples $(Y,P,e)$ is the fibre over $(R,p)$ of the equivalence of \lk{corollary.2.6.12}{Corollary\nobreakspace 2.6.12\null } on maximal subgroupoids, hence contractible.
This proves~\lk{section*.208}{\textup{{\textup  {(i)}}\null }}.

For~\lk{section*.209}{\textup{{\textup  {(ii)}}\null }}, the generator square of $P$ is cartesian (\lk{lemma.2.6.6}{Lemma\nobreakspace 2.6.6\null }):
\[
  \bigl(\Gen_j(P),\gamma_Y\bigr)\colon
  \Gen_j(Y)\xrightarrow{\ \simeq\ }\Gen_j(X)\mathop{\times}_{\Map(c_j,\Free X)}\Map(c_j,R).
\]
The corepresented functor $\Map(c_j,-)$ preserves pullbacks, so
\[
(p_*,f'_*)\colon\Map(c_j,R)\xrightarrow{\simeq}\Map(c_j,\Free X)\times_{\Map(c_j,D)}\Map(c_j,Z).
\]
Pasting the two pullbacks \cite[{Proposition~7.6.2.40, \href{https://kerodon.net/tag/03FZ}{Tag\nobreakspace 03FZ}}]{Lur18} gives the displayed equivalence, with second component $f'_*\gamma_Y$.

For~\lk{section*.210}{\textup{{\textup  {(iii)}}\null }}, a morphism is a monomorphism if and only if its diagonal is an equivalence (\lk{definition.1.1.4}{Definition\nobreakspace 1.1.4\null }, \cite[{Corollary~7.6.2.27, \href{https://kerodon.net/tag/05FT}{Tag\nobreakspace 05FT}}]{Lur18}).
By pullback pasting, $R\times_{\Free X}R\simeq\Free X\times_D(Z\times_DZ)$, and the diagonal of $p$ is the base change of the diagonal of $q$ along $R\times_{\Free X}R\to Z\times_DZ$.
The diagonal of $q$ is an equivalence, hence so is its base change.
\end{proof}

\begin{corollary}[Recognizing an inert pullback on generators]
\label{cor:cpd-inert-pullback-recognition}
In the setting of \lk{lemma.2.6.13}{Lemma\nobreakspace 2.6.13\null }, let $k\colon X'\to X$ be a computad map and let $g\colon\Free X'\to Z$ be a functor with $qg\simeq f\circ\Free k$; write $h\colon\Free X'\to R$ for the induced functor.
Suppose that for every $0\leq j\leq n$ the map
\[
  \bigl(\Gen_j(k),\,g_*\gamma_{X'}\bigr)\colon
  \Gen_j(X')\longrightarrow\Gen_j(X)\mathop{\times}_{\Map(c_j,D)}\Map(c_j,Z)
\]
is an equivalence.
Then $h$ is an equivalence.
\end{corollary}
\begin{proof}[prf:cpd-inert-pullback-recognition]
The functor $ph\simeq\Free k$ is inert (\lk{theorem.2.6.2}{Theorem\nobreakspace 2.6.2\null }) and $p$ is inert, so $h$ is inert by right cancellation (\lk{section*.86}{Proposition\nobreakspace 1.2.15\null \nobreakspace\textup{{\textup  {(iv)}}\null }}).
Under $\Free Y\simeq R$ (\lk{section*.208}{Lemma\nobreakspace 2.6.13\null \nobreakspace\textup{{\textup  {(i)}}\null }}), lift $h$ together with the given triangle $ph\simeq\Free k$ to a morphism $H\colon(X',k)\to(Y,P)$ in the computad slice over $X$ (\lk{corollary.2.6.12}{Corollary\nobreakspace 2.6.12\null }).
Naturality of the generator square of $H$ (\lk{lemma.2.6.6}{Lemma\nobreakspace 2.6.6\null }) and the defining pullback of $R$ identify the hypothesized map with $\Gen_j(H)$ followed by \lk{section*.209}{Lemma\nobreakspace 2.6.13\null \nobreakspace\textup{{\textup  {(ii)}}\null }}. This identifies the maps into the pullback with their compatibility homotopies over $\Map(c_j,D)$.
Thus $\Gen_j(H)$ is an equivalence for every $j$.
By \lk{lemma.2.6.1}{Lemma\nobreakspace 2.6.1\null }, $H$ is an equivalence, and so is $h\simeq\Free H$.
\end{proof}

\begin{lemma}[The unique point of an extended delooping is inert]
\label{lem:cpd-deloop-zero-inert}
Let $1\leq d\leq n$ and put $D_d=\iota_{d,n}(\Bdeloop{d}\N)\in\Catn{n}$ (\lk{definition.2.3.11}{Definition\nobreakspace 2.3.11\null }, \lk{section*.54}{Proposition\nobreakspace 1.1.24\null \nobreakspace\textup{{\textup  {(i)}}\null }}).
\begin{enumerate}[label=\textup{(\roman*)}]
  \item\ilb{item:cpd-deloop-zero-inert-cells}
    $\Map(c_j,D_d)\simeq\ast$ for $0\leq j<d$; for $d\leq j\leq n$, precomposition with $\walkingid^{j-d}\colon c_j\to c_d$ is an equivalence $\N\simeq\Map(c_d,D_d)\xrightarrow{\simeq}\Map(c_j,D_d)$.
    In particular every $\Map(c_j,D_d)$ is discrete.
  \item\ilb{item:cpd-deloop-zero-inert-point}
    There is a unique functor $0\colon\ast\to D_d$.
    For each $0\leq j\leq n$, let $0_j\in\Map(c_j,D_d)$ be the image of the unique $j$-cell of $\ast$; for $j\geq d$, it corresponds to $0\in\N$ under~\lk{section*.213}{\textup{{\textup  {(i)}}\null }}.
  \item\ilb{item:cpd-deloop-zero-inert-inert}
    The functor $0\colon\ast\to D_d$ is inert in $\Catn{n}$.
  \item\ilb{item:cpd-deloop-zero-inert-products}
    For a finite family $(d_e)_{e\in S}$ in $\{1,\ldots,n\}$ and $D=\prod_{e\in S}D_{d_e}$, the product $0\colon\ast\to D$ is inert, every $\Map(c_j,D)\simeq\prod_e\Map(c_j,D_{d_e})$ is discrete, and $0_j=(0_j)_{e\in S}$.
\end{enumerate}
\end{lemma}
\begin{proof}[prf:cpd-deloop-zero-inert]
For~\lk{section*.213}{\textup{{\textup  {(i)}}\null }}, the adjunction $\tau_{\leq d}\dashv\iota_{d,n}$ (\lk{section*.54}{Proposition\nobreakspace 1.1.24\null \nobreakspace\textup{{\textup  {(i)}}\null }}) gives $\Map(c_j,D_d)\simeq\Map(\tau_{\leq d}c_j,\Bdeloop{d}\N)$, where $\tau_{\leq d}c_j\simeq c_{\min(j,d)}$ and $\tau_{\leq d}(\walkingid)$ is an equivalence above dimension~$d$ (\lk{section*.55}{Proposition\nobreakspace 1.1.24\null \nobreakspace\textup{{\textup  {(ii)}}\null }}).
For $j\geq d$ this is $\Map(c_d,\Bdeloop{d}\N)\simeq\N$ (\lk{section*.140}{Lemma\nobreakspace 2.3.12\null \nobreakspace\textup{{\textup  {(ii)}}\null }}), and precomposition with $\walkingid^{j-d}$ transposes to precomposition with an equivalence.
For $j<d$, the globe $c_j$ lies in $\Catn{d-1}$ (\lk{section*.71}{Lemma\nobreakspace 1.1.29\null \nobreakspace\textup{{\textup  {(ii)}}\null }}), so $\Map(c_j,\Bdeloop{d}\N)\simeq\Map(c_j,(\Bdeloop{d}\N)_{\leq d-1})\simeq\ast$ by \lk{section*.72}{Lemma\nobreakspace 1.1.29\null \nobreakspace\textup{{\textup  {(iii)}}\null }}, \lk{section*.139}{Lemma\nobreakspace 2.3.12\null \nobreakspace\textup{{\textup  {(i)}}\null }} and \lk{section*.74}{Lemma\nobreakspace 1.1.29\null \nobreakspace\textup{{\textup  {(v)}}\null }}.

For~\lk{section*.214}{\textup{{\textup  {(ii)}}\null }}, $\ast\simeq c_0$ (\lk{section*.74}{Lemma\nobreakspace 1.1.29\null \nobreakspace\textup{{\textup  {(v)}}\null }}) and $\Map(c_0,D_d)\simeq\ast$ because $d\geq1$.
For $j\geq d$, the $j$-cell $c_j\to c_0$ factors through $\walkingid^{j-d}$, and the $d$-cell $c_d\to c_0\to D_d$ transposes to $c_d\to c_0\to\Bdeloop{d}\N$, which factors through $\walkingid\colon c_d\to c_{d-1}$; it is therefore an identity $d$-cell, equal to $0$ by \lk{section*.141}{Lemma\nobreakspace 2.3.12\null \nobreakspace\textup{{\textup  {(iii)}}\null }}.

For~\lk{section*.215}{\textup{{\textup  {(iii)}}\null }}, the inclusion $\iota_{d,n}$ preserves limits (\lk{section*.70}{Lemma\nobreakspace 1.1.29\null \nobreakspace\textup{{\textup  {(i)}}\null }}), so $0$ is $\iota_{d,n}$ of the point $\ast\to\Bdeloop{d}\N$, and by \lk{section*.94}{Lemma\nobreakspace 1.2.17\null \nobreakspace\textup{{\textup  {(ii)}}\null }} it suffices to show that this point is inert in $\Catn{d}$.
By \lk{proposition.1.2.14}{Proposition\nobreakspace 1.2.14\null }, it suffices that for every $0\leq i<d$ the square \lk{equation.1.3}{Equation\nobreakspace 1.3\null } (\lk{lemma.1.2.10}{Lemma\nobreakspace 1.2.10\null }) for $a=\nabla_{i,d}$ and $b=0$ is cartesian.
Its upper corners are mapping spaces into the terminal object, so it is cartesian exactly when the fibre of $\nabla_{i,d}^*\colon\Map(c_d\amalg_{c_i}c_d,\Bdeloop{d}\N)\to\Map(c_d,\Bdeloop{d}\N)$ over the image $0$ of the unique $d$-cell of $\ast$ is contractible.
Mapping out of the pushout and using $\Map(c_i,\Bdeloop{d}\N)\simeq\ast$ identifies the source with $\N\times\N$, and $\nabla_{i,d}^*$ with addition (\lk{section*.142}{Lemma\nobreakspace 2.3.12\null \nobreakspace\textup{{\textup  {(iv)}}\null }}).
Its fibre over $0$ is the single point $(0,0)$ of the discrete space $\N\times\N$.

For~\lk{section*.216}{\textup{{\textup  {(iv)}}\null }}, inert functors are closed under small limits in $\Fun([1],\Catn{n})$ (\lk{section*.85}{Proposition\nobreakspace 1.2.15\null \nobreakspace\textup{{\textup  {(iii)}}\null }}), and the product of the arrows $0\colon\ast\to D_{d_e}$ is $0\colon\ast\to D$.
The functor $\Map(c_j,-)$ preserves products, and finite products of discrete spaces are discrete.
\end{proof}

\begin{lemma}[Functors into a target with discrete globes are detected on generators]
\label{lem:cpd-discrete-target-generator-detection}
Let $n\geq0$ and let $D\in\Catn{n}$ have discrete spaces $\Map(c_j,D)$ for all $0\leq j\leq n$.
For every $X\in\Cpd_n$, the space $\Map(\Free X,D)$ is discrete, and the map
\[
  \Map(\Free X,D)\longrightarrow\prod_{j=0}^n\Map_{\Spa}\bigl(\Gen_j(X),\Map(c_j,D)\bigr),
  \qquad F\longmapsto\bigl(F_*\gamma_X\bigr)_{0\leq j\leq n},
\]
is a monomorphism.
In particular, two functors $\Free X\to D$ with homotopic values on all generators are homotopic.
\end{lemma}
\begin{proof}[prf:cpd-discrete-target-generator-detection]
First, $\Map(\partial c_k,D)$ is discrete for $0\leq k\leq n$, by induction on~$k$: $\partial c_0$ is initial (\lk{notation.1.1.26}{Notation\nobreakspace 1.1.26\null }), and $\partial c_k\simeq c_{k-1}\amalg_{\partial c_{k-1}}c_{k-1}$ (\lk{section*.57}{Lemma\nobreakspace 1.1.27\null \nobreakspace\textup{{\textup  {(i)}}\null }}), so $\Map(\partial c_k,D)$ is a pullback of discrete spaces, hence discrete \cite[{Corollary~7.3.8.7, \href{https://kerodon.net/tag/06TJ}{Tag\nobreakspace 06TJ}}]{Lur18}.

We show by induction on $0\leq j\leq n$ that $\Map(\Free X_{\leq j},D)$ is discrete and embeds by generator values into the product, over $i\leq j$, of the spaces $\Map_{\Spa}(\Gen_i(X),\Map(c_i,D))$; here $\Free X_{\leq j}$ means $\Free$ of the extension of $X_{\leq j}$, equivalently $\iota\Free(X_{\leq j})$ (\lk{lemma.2.1.7}{Lemma\nobreakspace 2.1.7\null }).
For $j=0$, $\Free X_{\leq0}\simeq\Gen_0(X)\times c_0$, so $\Map(\Free X_{\leq0},D)\simeq\Map_{\Spa}(\Gen_0(X),\Map(c_0,D))$ (\lk{lemma.1.1.9}{Lemma\nobreakspace 1.1.9\null }), a limit of discrete spaces.
For $j\geq1$, write $E=\Gen_j(X)$.
Mapping the defining pushout $\Free X_{\leq j}\simeq(\Free X_{\leq j-1})[\partial_j]$ (\lk{definition.2.1.2}{Definition\nobreakspace 2.1.2\null }) into $D$ gives, by \lk{lemma.1.1.9}{Lemma\nobreakspace 1.1.9\null },
\begin{equations*}
  \Map(\Free X_{\leq j},D) & \simeq & \Map(\Free X_{\leq j-1},D)\\
  && {}\mathop{\times}_{\Map_{\Spa}(E,\Map(\partial c_j,D))}\Map_{\Spa}\bigl(E,\Map(c_j,D)\bigr),
\end{equations*}
whose second projection is $F\mapsto F_*\gamma_{X_{\leq j}}$ on $E$ (\lk{definition.2.1.8}{Definition\nobreakspace 2.1.8\null }).
All three terms are discrete, so the pullback is discrete, and its map to the product of the outer terms is a monomorphism: its fibres are path spaces of the discrete space $\Map_{\Spa}(E,\Map(\partial c_j,D))$, hence empty or contractible (\lk{lemma.1.1.5}{Lemma\nobreakspace 1.1.5\null }).
Composing with the inductive monomorphism on the first factor proves the claim for $j$, and $j=n$ gives the lemma.
\end{proof}

\begin{lemma}[Zero fibres of degree functors delete generators]
\label{lem:cpd-zero-fibre-generator-deletion}
Let $n\geq1$, let $(d_e)_{e\in S}$ be a finite family in $\{1,\ldots,n\}$, and let $D=\prod_{e\in S}\iota_{d_e,n}(\Bdeloop{d_e}\N)$ with zero cells $0_j$ as in \lk{lemma.2.6.15}{Lemma\nobreakspace 2.6.15\null }.
Let $K\in\Cpd_n$, let $f\colon\Free K\to D$ be a functor, and let $k\colon K'\to K$ be a computad map such that, for every $0\leq j\leq n$, $\Gen_j(k)$ is an equivalence onto the union of components of $\Gen_j(K)$ on which $f_*\gamma_K$ takes the value $0_j$.
Then $f\circ\Free k$ factors through $0\colon\ast\to D$, and the induced functor
\[
  \Free K'\xrightarrow{\ \simeq\ }\Free K\mathop{\times}_D\ast
\]
is an equivalence.
In particular, for every $T\in\Catn{n}$, $\Map(T,\Free K')\simeq\Map(T,\Free K)\times_{\Map(T,D)}\Map(T,\ast)$; for $T=c_j$, the map $\Map(c_j,\Free k)$ is an equivalence onto the union of components of $j$-cells $z$ with $f_*z=0_j$.
\end{lemma}
\begin{proof}[prf:cpd-zero-fibre-generator-deletion]
For $x\in\Gen_j(K')$, the generator square of $k$ (\lk{lemma.2.6.6}{Lemma\nobreakspace 2.6.6\null }) gives $(f\circ\Free k)_*\gamma_{K'}(x)\simeq f_*\gamma_K(\Gen_j(k)x)=0_j$, which is also the value of the composite $\Free K'\to\ast\xrightarrow{0}D$ on $x$.
Every $\Map(c_j,D)$ is discrete (\lk{section*.216}{Lemma\nobreakspace 2.6.15\null \nobreakspace\textup{{\textup  {(iv)}}\null }}), so \lk{lemma.2.6.16}{Lemma\nobreakspace 2.6.16\null } gives $f\circ\Free k\simeq0\circ{!}$.
Apply \lk{corollary.2.6.14}{Corollary\nobreakspace 2.6.14\null } with $X=K$, $X'=K'$, $Z=\ast$, $q=0$ (inert by \lk{section*.216}{Lemma\nobreakspace 2.6.15\null \nobreakspace\textup{{\textup  {(iv)}}\null }}) and $g={!}$.
The point $0_j\colon\ast\to\Map(c_j,D)$ is an equivalence onto a component of a discrete space, hence a monomorphism, and so is its base change $\Gen_j(K)\times_{\Map(c_j,D)}\ast\to\Gen_j(K)$, which is therefore an equivalence onto the union of components on which $f_*\gamma_K$ is $0_j$ (\lk{lemma.1.1.5}{Lemma\nobreakspace 1.1.5\null }).
By hypothesis $\Gen_j(k)$ is an equivalence onto the same union, so the map of the corollary is an equivalence and $\Free K'\simeq\Free K\times_D\ast$.
The last assertions follow because $\Map(T,-)$ preserves pullbacks.
\end{proof}

\begin{corollary}[Inert slices over free categories are closed under small colimits]
\label{cor:cpd-inert-slice-colimits}
Let $n\geq0$ and let $X\in\Cpd_n$.
The full subcategory $(\Catn{n})^{\Inert}_{/\Free X}$ is closed under small colimits in $(\Catn{n})_{/\Free X}$, and these colimits are created by the domain projection $(\Catn{n})_{/\Free X}\to\Catn{n}$.
\end{corollary}
\begin{proof}[prf:cpd-inert-slice-colimits]
Because $\Free\colon\Cpd_n\to\Catn{n}$ preserves small colimits (\lk{lemma.2.1.7}{Lemma\nobreakspace 2.1.7\null }) and overcategory projections create and preserve small colimits (\cite[{Proposition~7.1.4.26, \href{https://kerodon.net/tag/02KB}{Tag\nobreakspace 02KB}}]{Lur18}, \cite[{Corollary~7.1.4.27, \href{https://kerodon.net/tag/02KC}{Tag\nobreakspace 02KC}}]{Lur18}), the composite $(\Cpd_n)_{/X}\xrightarrow{\simeq}(\Catn{n})^{\Inert}_{/\Free X}\hookrightarrow(\Catn{n})_{/\Free X}$ (\lk{corollary.2.6.12}{Corollary\nobreakspace 2.6.12\null }) preserves small colimits.
Hence $(\Catn{n})^{\Inert}_{/\Free X}$ is closed under small colimits in $(\Catn{n})_{/\Free X}$, created by the projection to $\Catn{n}$.
\end{proof}

\section{The cofree computad and the universal free category}\label{sec:cpd-adjoint}

\begin{construction}[One-step cofree computad]
\label{con:cpd-cofree}
Let $n\geq1$, and let $G\colon\Catn{n-1}\to\Cpd_{n-1}$ be a functor equipped with a natural transformation $\varepsilon\colon\Free\circ G\to\id_{\Catn{n-1}}$.
For every $D\in\Catn{n}$, write $c_D\colon\Free G(D_{\leq n-1})\xrightarrow{\varepsilon_{D_{\leq n-1}}}D_{\leq n-1}\to D$ for $\varepsilon_{D_{\leq n-1}}$ followed by the truncation counit, and form the pullback
\[
  E_D=\Map(c_n,D)\mathop{\times}_{\Map(\partial c_n,D)}\Map\bigl(\partial c_n,\Free G(D_{\leq n-1})\bigr)
\]
along $(c_D)_*\colon\Map(\partial c_n,\Free G(D_{\leq n-1}))\to\Map(\partial c_n,D)$.
Define the functor $U_n^{(G,\varepsilon)}\colon\Catn{n}\to\Cpd_n$ by
\[
  U_n^{(G,\varepsilon)}(D)=\bigl(G(D_{\leq n-1}),\,E_D,\,\pr_2\bigr).
\]
\end{construction}

\begin{proposition}[The cofree computad]
\label{prop:past-synthesis-realization-right-adjoint}
For every $n\geq0$, the free functor $\Free\colon\Cpd_n\to\Catn{n}$ admits a right adjoint $U_n\colon\Catn{n}\to\Cpd_n$, given recursively by $U_0=\id_{\Spa}$ and $U_n=U_n^{(U_{n-1},\varepsilon_{n-1})}$ for $n\geq1$ (\lk{construction.2.7.1}{Construction\nobreakspace 2.7.1\null }), where $\varepsilon_{n-1}\colon\Free U_{n-1}\to\id_{\Catn{n-1}}$ is the counit.
In particular, for every $D\in\Catn{n}$, we have $(U_nD)_{\leq n-1}=U_{n-1}(D_{\leq n-1})$ (for $n\geq1$), $\Gen_0(U_nD)\simeq\Map(c_0,D)$, and
\[
  \Gen_j(U_nD)\simeq\Map(c_j,D)\mathop{\times}_{\Map(\partial c_j,D)}\Map\bigl(\partial c_j,\Free U_{j-1}(D_{\leq j-1})\bigr)
  \qquad(1\leq j\leq n).
\]
\end{proposition}
\begin{proof}[prf:past-synthesis-realization-right-adjoint]
Induct on $n$, starting with $U_0=\id_{\Spa}$.
For $n\geq1$, let $X=(X_{<n},E,\partial_n)\in\Cpd_n$ and $D\in\Catn{n}$, and put $B_D=\Free U_{n-1}(D_{\leq n-1})$ and $E_D=\Map(c_n,D)\times_{\Map(\partial c_n,D)}\Map(\partial c_n,B_D)$ (\lk{construction.2.7.1}{Construction\nobreakspace 2.7.1\null }).
By \lk{equation.2.1}{Equation\nobreakspace 2.1\null } (\lk{lemma.2.1.3}{Lemma\nobreakspace 2.1.3\null }), the pullback defining $E_D$, and $\Free\dashv U_{n-1}$,
\begin{equations*}[rL]
  &\Map_{\Cpd_n}\bigl(X,\,U_n^{(U_{n-1},\varepsilon_{n-1})}(D)\bigr)\\
  &\qquad\simeq\Map_{\Cpd_{n-1}}\bigl(X_{<n},U_{n-1}(D_{\leq n-1})\bigr)\mathop{\times}_{\Map(E,\Map(\partial c_n,B_D))}\Map(E,E_D)\\
  &\qquad\simeq\Map(\Free X_{<n},D_{\leq n-1})\mathop{\times}_{\Map(E,\Map(\partial c_n,D))}\Map\bigl(E,\Map(c_n,D)\bigr)\\
  &\qquad\simeq\Map(\Free X,D),
\end{equations*}
using the defining pushout of $\Free X$ (\lk{definition.2.1.2}{Definition\nobreakspace 2.1.2\null }) and \lk{section*.72}{Lemma\nobreakspace 1.1.29\null \nobreakspace\textup{{\textup  {(iii)}}\null }}.
Naturality in $X$ and $D$ gives $\Free\dashv U_n$ \cite[{dual of Corollary~6.2.6.2, \href{https://kerodon.net/tag/02J9}{Tag\nobreakspace 02J9}}]{Lur18}.
Iterating $(U_nD)_{\leq n-1}=U_{n-1}(D_{\leq n-1})$ and applying \lk{lemma.1.1.29}{Lemma\nobreakspace 1.1.29\null }\lk{section*.71}{\textup{{\textup  {(ii)}}\null }}, \lk{section*.72}{\textup{{\textup  {(iii)}}\null }} yields the displayed formula for $\Gen_j(U_nD)$.
\end{proof}

\begin{lemma}[The terminal computad]
\label{lem:cpd-terminal}
Let $\{\bullet\}$ be the terminal object of $\Catn{n}$ (\lk{section*.74}{Lemma\nobreakspace 1.1.29\null \nobreakspace\textup{{\textup  {(v)}}\null }}).
The $\infty$-category $\Cpd_n$ has a terminal object $U_n(\{\bullet\})$, given recursively by $\ast\in\Spa$ for $n=0$ and by
\[
  U_n(\{\bullet\})\simeq\Bigl(U_{n-1}(\{\bullet\}),\,\Map\bigl(\partial c_n,\Free U_{n-1}(\{\bullet\})\bigr),\,\id\Bigr)
  \qquad(n\geq1).
\]
\end{lemma}
\begin{proof}[prf:cpd-terminal]
As a right adjoint (\lk{proposition.2.7.2}{Proposition\nobreakspace 2.7.2\null }), $U_n$ preserves terminal objects \cite[{Corollary~7.1.4.28, \href{https://kerodon.net/tag/02KE}{Tag\nobreakspace 02KE}}]{Lur18}, so $U_n(\{\bullet\})$ is terminal in $\Cpd_n$.
Evaluating the recursive formula of \lk{proposition.2.7.2}{Proposition\nobreakspace 2.7.2\null } at $D=\{\bullet\}$ gives the displayed presentation.
\end{proof}

\begin{definition}[The universal free $(\infty,n)$-category]
\label{def:cpd-universal-free-category}
For every $n\geq0$, the \emph{universal free $(\infty,n)$-category} is $\Univ{n}:=\Free U_n(\{\bullet\})$ (\lk{lemma.2.7.3}{Lemma\nobreakspace 2.7.3\null }).
For $X\in\Cpd_n$, write $!_X\colon X\to U_n(\{\bullet\})$ for the unique morphism to the terminal computad.
\end{definition}

\begin{notation}[The free-category monad]
\label{not:cpd-monad}
Write $\Tmon{n}=U_n\Free$ for the monad of the adjunction $\Free\dashv U_n$ (\lk{proposition.2.7.2}{Proposition\nobreakspace 2.7.2\null }), with unit $\eta^{\Tmon{}}\colon\id\to\Tmon{n}$, counit $\varepsilon\colon\Free U_n\to\id$, and multiplication $U_n\varepsilon\Free$.
\end{notation}

\begin{corollary}[The universal free category]
\label{cor:cpd-universal-classifier}
For every $n\geq0$, the free functor induces an equivalence of $\infty$-categories
\[
  \Cpd_n\xrightarrow{\ \simeq\ }(\Catn{n})^{\Inert}_{/\Univ{n}},
  \qquad
  X\longmapsto\bigl(\Free(!_X)\colon\Free X\inertto\Univ{n}\bigr)
\]
(\lk{definition.2.7.4}{Definition\nobreakspace 2.7.4\null }).
In particular, for every $C\in\Free_n$ the space of inert functors $C\inertto\Univ{n}$ is contractible.
\end{corollary}
\begin{proof}[prf:cpd-universal-classifier]
Since $U_n(\{\bullet\})$ is terminal in $\Cpd_n$ (\lk{lemma.2.7.3}{Lemma\nobreakspace 2.7.3\null }), $(\Cpd_n)_{/U_n(\{\bullet\})}\to\Cpd_n$ is a trivial fibration; composing a section $X\mapsto(X,!_X)$ with $\Free_{/U_n(\{\bullet\})}$ (\lk{corollary.2.6.12}{Corollary\nobreakspace 2.6.12\null }) gives the equivalence.
For $C\simeq\Free X$, the space of inert functors $C\inertto\Univ{n}$ is $\Map_{\Cpd_n}(X,U_n(\{\bullet\}))\simeq\ast$ (\lk{theorem.2.6.2}{Theorem\nobreakspace 2.6.2\null }).
\end{proof}

\begin{notation}[Monads, algebras, and comonadicity]
\label{not:nerve-ha-monadicity}
Working in the universe $\mathcal U_2$ (\lk{convention.1.1.1}{Convention\nobreakspace 1.1.1\null }), for a monad $T\in\Alg(\mathrm{End}(\cB))$ on an $\infty$-category $\cB$, write $\Alg_T(\cB):=\mathrm{LMod}_T(\cB)$ for its $\infty$-category of left modules.
For an adjunction $F\dashv U\colon\cB\rightleftarrows\cA$, write $\Coalg_{FU}(\cA):=(\Alg_{(FU)^{\op}}(\cA^{\op}))^{\op}$, and say that $F$ is \emph{comonadic} if the comparison functor $\cB\to\Coalg_{FU}(\cA)$ is an equivalence.
\end{notation}

\begin{corollary}[Completeness of $\Cpd_n$ and comonadicity of $\Free$]
\label{cor:cpd-limits-comonadicity}
For every $n\geq0$, the $\infty$-category $\Cpd_n$ admits all small limits, the free functor $\Free\colon\Cpd_n\to\Catn{n}$ is conservative and preserves all small weakly contractible limits (in particular, all pullbacks and cosimplicial totalizations), and the adjunction $\Free\dashv U_n$ (\lk{proposition.2.7.2}{Proposition\nobreakspace 2.7.2\null }) is comonadic:
\[
  \Cpd_n\xrightarrow{\ \simeq\ }\Coalg_{\Free U_n}\bigl(\Catn{n}\bigr).
\]
\end{corollary}
\begin{proof}[prf:cpd-limits-comonadicity]
By \lk{corollary.2.7.6}{Corollary\nobreakspace 2.7.6\null }, the functor $\Free\colon\Cpd_n\to\Catn{n}$ factors as
\[
  \Cpd_n
  \xrightarrow{\ \simeq\ }
  (\Catn{n})^{\Inert}_{/\Univ{n}}
  \hookrightarrow
  (\Catn{n})_{/\Univ{n}}
  \xrightarrow{\ \mathrm{dom}\ }
  \Catn{n}.
\]
Because $\Catn{n}$ is presentable (\lk{convention.1.1.7}{Convention\nobreakspace 1.1.7\null }), the overcategory $(\Catn{n})_{/\Univ{n}}$ is presentable \cite[{Proposition~9.5.4.1, \href{https://kerodon.net/tag/06P6}{Tag\nobreakspace 06P6}}]{Lur18} and therefore complete \cite[{Theorem~9.5.1.1, \href{https://kerodon.net/tag/06PU}{Tag\nobreakspace 06PU}}]{Lur18}.
By \lk{proposition.1.2.15}{Proposition\nobreakspace 1.2.15\null } and \lk{lemma.1.3.3}{Lemma\nobreakspace 1.3.3\null }, the middle inclusion exhibits $(\Catn{n})^{\Inert}_{/\Univ{n}}$ as a reflective full subcategory of $(\Catn{n})_{/\Univ{n}}$; therefore $(\Catn{n})^{\Inert}_{/\Univ{n}}\simeq\Cpd_n$ admits all small limits, and the inclusion preserves all small limits \cite[{Corollary~7.1.4.28, \href{https://kerodon.net/tag/02KE}{Tag\nobreakspace 02KE}}]{Lur18}.
The domain projection $\mathrm{dom}\colon(\Catn{n})_{/\Univ{n}}\to\Catn{n}$ is a right fibration \cite[{Proposition~4.3.6.1, \href{https://kerodon.net/tag/018F}{Tag\nobreakspace 018F}}]{Lur18}, hence preserves all small weakly contractible limits \cite[{Corollary~7.1.7.5, \href{https://kerodon.net/tag/02KT}{Tag\nobreakspace 02KT}}]{Lur18}.
Consequently, $\Free$ preserves all small weakly contractible limits; since the cospan category and $\Delta$ each have a terminal object, this includes all pullbacks and cosimplicial totalizations.
Finally, $\Free$ is conservative (\lk{lemma.2.6.1}{Lemma\nobreakspace 2.6.1\null }), so the right adjoint $\Free^{\op}$ of the opposite adjunction $U_n^{\op}\dashv\Free^{\op}$ is conservative, and $\Cpd_n^{\op}$ admits, and $\Free^{\op}$ preserves, all geometric realizations.
Applying \lk{proposition.A.7.3}{Proposition\nobreakspace A.7.3\null } to this opposite adjunction shows that $\Free$ is comonadic (\lk{notation.2.7.7}{Notation\nobreakspace 2.7.7\null }).
\end{proof}

\section{Relative cell attachments}\label{sec:cpd-relative}

Attaching cells to an arbitrary free category stays free (\lk{lemma.2.8.2}{Lemma\nobreakspace 2.8.2\null }).
Pushing out a generator-monomorphic computad map along a functor into a free category yields a free category obtained by adjoining the complementary generators (\lk{proposition.2.8.4}{Proposition\nobreakspace 2.8.4\null }).

\begin{construction}[Attaching cells to a computad]
\label{con:cpd-computad-attachment}
Let $n\geq0$, let $Z\in\Cpd_n$, let $0\leq k\leq n$, let $E\in\Spa$, and let $\pi\colon E\to\Map(\partial c_k,\Free Z)$ be a map of spaces.
\begin{enumerate}[label=\textup{(\arabic*)}]
  \item
    If $k=0$, set $Z[\pi]=Z\amalg E$ in $\Cpd_n$ (with $E\in\Cpd_0\hookrightarrow\Cpd_n$, \lk{lemma.2.1.7}{Lemma\nobreakspace 2.1.7\null }), and let $\mathrm{in}_Z\colon Z\to Z[\pi]$ be the first coproduct leg.
  \item
    If $1\leq k\leq n$, then $\partial c_k\in\Catn{k-1}$ (\lk{section*.71}{Lemma\nobreakspace 1.1.29\null \nobreakspace\textup{{\textup  {(ii)}}\null }}), so \lk{section*.72}{Lemma\nobreakspace 1.1.29\null \nobreakspace\textup{{\textup  {(iii)}}\null }} and \lk{corollary.2.4.1}{Corollary\nobreakspace 2.4.1\null } factor $\pi$ uniquely up to contractible choice through a map $\bar\pi\colon E\to\Map(\partial c_k,\Free Z_{\leq k-1})$.
    Set $Z_{\leq k-1}[\bar\pi]=(Z_{\leq k-1},E,\bar\pi)\in\Cpd_k\hookrightarrow\Cpd_n$ and form the pushout
    \[
      Z[\pi]=Z\mathop{\amalg}_{Z_{\leq k-1}}Z_{\leq k-1}[\bar\pi]
    \]
    in $\Cpd_n$ (\lk{lemma.2.1.7}{Lemma\nobreakspace 2.1.7\null }), with first pushout leg $\mathrm{in}_Z\colon Z\to Z[\pi]$.
\end{enumerate}
\end{construction}

\needspace{6\baselineskip}
\begin{lemma}[Attaching cells to a free category]
\label{lem:cpd-attach-to-free}
In the setting of \lk{construction.2.8.1}{Construction\nobreakspace 2.8.1\null }, the computad map $\mathrm{in}_Z\colon Z\to Z[\pi]$ satisfies:
\begin{enumerate}[label=\textup{(\roman*)}]
  \item\ilb{item:cpd-attach-to-free-computad-attachment-realizes-categorical-pushout}
    under $\Free Z$, there is an equivalence
    \[
      \Free\bigl(Z[\pi]\bigr)\simeq(\Free Z)[\pi]=\Free Z\mathop{\amalg}_{E\times\partial c_k}(E\times c_k);
    \]
  \item\ilb{item:cpd-attach-to-free-generators-attached-computad}
    $\Gen_d(\mathrm{in}_Z)$ is an equivalence for $d\neq k$, and $\Gen_k(\mathrm{in}_Z)$ is the summand inclusion $\Gen_k(Z)\to\Gen_k(Z)\amalg E\simeq\Gen_k(Z[\pi])$, under which the $k$-generator map of $Z[\pi]$ on $E$ is adjoint to $E\times c_k\to(\Free Z)[\pi]$;
  \item\ilb{item:cpd-attach-to-free-attachment-inclusion-inert}
    the pushout leg $\mathrm{in}_{\Free Z}\colon\Free Z\inertto(\Free Z)[\pi]$ (\lk{definition.2.1.1}{Definition\nobreakspace 2.1.1\null }) is inert.
\end{enumerate}
\end{lemma}
\begin{proof}[prf:cpd-attach-to-free]
If $k=0$, then $\partial c_0=\varnothing$ (\lk{notation.1.1.26}{Notation\nobreakspace 1.1.26\null }) and $(\Free Z)[\pi]\simeq\Free Z\amalg E\simeq\Free(Z\amalg E)$, giving~\lk{section*.225}{\textup{{\textup  {(i)}}\null }}--\lk{section*.227}{\textup{{\textup  {(iii)}}\null }} by \lk{lemma.2.1.7}{Lemma\nobreakspace 2.1.7\null } and \lk{theorem.2.6.2}{Theorem\nobreakspace 2.6.2\null }.
Assume $1\leq k\leq n$.
Since $\Free$ and $\Gen_d$ preserve colimits (\lk{lemma.2.1.7}{Lemma\nobreakspace 2.1.7\null }), pasting pushouts gives $\Free(Z[\pi])\simeq\Free Z\amalg_{\Free Z_{\leq k-1}}(\Free Z_{\leq k-1})[\bar\pi]\simeq(\Free Z)[\pi]$ under $\Free Z$ and $\Gen_d(Z[\pi])\simeq\Gen_d(Z)\amalg_{\Gen_d(Z_{\leq k-1})}\Gen_d(Z_{\leq k-1}[\bar\pi])$.
This yields~\lk{section*.225}{\textup{{\textup  {(i)}}\null }}, and naturality of $\gamma$ along $Z_{\leq k-1}[\bar\pi]\to Z[\pi]$ (\lk{definition.2.1.8}{Definition\nobreakspace 2.1.8\null }) yields~\lk{section*.226}{\textup{{\textup  {(ii)}}\null }}.
Finally, $\mathrm{in}_{\Free Z}\colon\Free Z\to(\Free Z)[\pi]$ identifies with $\Free(\mathrm{in}_Z)$, which is inert by \lk{theorem.2.6.2}{Theorem\nobreakspace 2.6.2\null }, proving~\lk{section*.227}{\textup{{\textup  {(iii)}}\null }}.
\end{proof}

\begin{notation}[Complementary generators]
\label{not:cpd-complementary-generators}
For a computad map $j\colon X\to Y$ in $\Cpd_n$ such that $\Gen_k(j)$ is a monomorphism of spaces (\lk{lemma.1.1.5}{Lemma\nobreakspace 1.1.5\null }), write $\Gen_k(Y\setminus X)\subseteq\Gen_k(Y)$ for the complementary union of components, so that $\Gen_k(Y)\simeq\Gen_k(X)\amalg\Gen_k(Y\setminus X)$.
\end{notation}

\begin{proposition}[Relative cell attachments]
\label{prop:cpd-relative-attachment}
Let $n\geq0$, let $j\colon X\to Y$ be a morphism of $\Cpd_n$ such that $\Gen_k(j)$ is a monomorphism of spaces for every $0\leq k\leq n$, and let $g\colon\Free X\to B$ be a functor in $\Catn{n}$ with $B\in\Free_n$.
Form the pushout in $\Catn{n}$:
\[
  \dg{46}{106.905pt}{29.25124pt}{31.98164pt}
\]
Then $B'\in\Free_n$ and $g'\colon B\inertto B'$ is inert; for every $0\leq k\leq n$, there is an equivalence $\Gen_k(B')\simeq\Gen_k(B)\amalg\Gen_k(Y\setminus X)$ (\lk{notation.2.8.3}{Notation\nobreakspace 2.8.3\null }) under which $\Gen_k(g')$ is the summand inclusion and $\bar g_*\circ\gamma\simeq\gamma$ on $\Gen_k(Y\setminus X)\subseteq\Gen_k(Y)$.
If $g$ is active, then $\bar g$ is active.
\end{proposition}
\begin{proof}[prf:cpd-relative-attachment]
For every $0\leq k\leq n$, write $E_k=\Gen_k(Y\setminus X)$, so $\Gen_k(Y)\simeq\Gen_k(X)\amalg E_k$ (\lk{notation.2.8.3}{Notation\nobreakspace 2.8.3\null }).
For $-1\leq k\leq n$, set $B^{\leq k}=B\amalg_{\Free(X_{\leq k})}\Free(Y_{\leq k})$ in $\Catn{n}$ along $g\circ\Free(X_{\leq k}\to X)$, so that $B^{\leq -1}\simeq B$ and $B^{\leq n}\simeq B'$.
For $k=0$, $Y_{\leq0}\simeq X_{\leq0}\amalg E_0$ gives $B^{\leq 0}\simeq B\amalg E_0=B^{\leq -1}[\pi_0']$ for the unique map $\pi_0'\colon E_0\to\Map(\partial c_0,B)\simeq\ast$.
For $1\leq k\leq n$, splitting $\Gen_k(Y)\simeq\Gen_k(X)\amalg E_k$ in the defining pushout of $\Free(Y_{\leq k})$ (\lk{definition.2.1.2}{Definition\nobreakspace 2.1.2\null }) and pasting with $\Free(X_{\leq k})$ gives
\[
  \Free(Y_{\leq k})
  \simeq\Bigl(\Free(Y_{\leq k-1})\mathop{\amalg}_{\Free(X_{\leq k-1})}\Free(X_{\leq k})\Bigr)
  \mathop{\amalg}_{E_k\times\partial c_k}(E_k\times c_k).
\]
Pushing out along $\Free(X_{\leq k})\to B$ and pasting along $\Free(X_{\leq k-1})\to\Free(X_{\leq k})\to B$ yields $B^{\leq k}\simeq B^{\leq k-1}[\pi_k']$, where $\pi_k'$ restricts the attaching map of $Y_{\leq k}$ to $E_k$ followed by $\Free(Y_{\leq k-1})\to B^{\leq k-1}$.

We show by induction on $-1\leq k\leq n$ that there exists a computad $Z_k\in\Cpd_n$ with $B^{\leq k}\simeq\Free Z_k$ and, for $k\geq0$, a computad map $\mathrm{in}_k\colon Z_{k-1}\to Z_k$ whose image under $\Free$ is $B^{\leq k-1}\to B^{\leq k}$, such that $\Gen_d(\mathrm{in}_k)$ is an equivalence for $d\neq k$, $\Gen_k(\mathrm{in}_k)$ is the summand inclusion $\Gen_k(Z_{k-1})\to\Gen_k(Z_{k-1})\amalg E_k$, and $\gamma_{Z_k,k}|_{E_k}$ is adjoint to $E_k\times c_k\to\Free(Y_{\leq k})\to B^{\leq k}$.
For $k=-1$, take $Z_{-1}=\Gen(B)$ (\lk{notation.2.6.4}{Notation\nobreakspace 2.6.4\null }).
For $0\leq k\leq n$, given $Z_{k-1}$ with $\Free Z_{k-1}\simeq B^{\leq k-1}$, applying \lk{construction.2.8.1}{Construction\nobreakspace 2.8.1\null } and \lk{lemma.2.8.2}{Lemma\nobreakspace 2.8.2\null } to $Z_{k-1}$ and $\pi_k'$ produces $Z_k=Z_{k-1}[\pi_k']$ and $\mathrm{in}_k=\mathrm{in}_{Z_{k-1}}\colon Z_{k-1}\to Z_k$ satisfying all inductive claims.

At $k=n$, we obtain $B'\simeq\Free Z_n\in\Free_n$, and $g'\simeq\Free(\mathrm{in}_n\circ\cdots\circ\mathrm{in}_0)$ is inert (\lk{theorem.2.6.2}{Theorem\nobreakspace 2.6.2\null }) and induces $\Gen_d(B)\to\Gen_d(B)\amalg E_d\simeq\Gen_d(B')$ for every $0\leq d\leq n$.
Naturality of $\gamma$ (\lk{definition.2.1.8}{Definition\nobreakspace 2.1.8\null }) along $\mathrm{in}_n\circ\cdots\circ\mathrm{in}_{d+1}$ makes $\gamma_{B',d}|_{E_d}$ adjoint to the upper route in the commuting diagram
\[
  \dg{47}{168.30878pt}{25.69466pt}{27.78308pt}
\]
and the lower route is adjoint to $\bar g_*\circ\gamma|_{E_d}$, yielding $\bar g_*\circ\gamma\simeq\gamma$ on $E_d$.
Finally, if $g$ is active, then its cobase change $\bar g$ is active by \lk{section*.90}{Corollary\nobreakspace 1.2.16\null \nobreakspace\textup{{\textup  {(i)}}\null }}.
\end{proof}

\section{Finite CW homotopy types}\label{sec:cpd-finite-cw}

This section collects the closure properties, dimension bounds, and homological invariants of spaces of finite CW homotopy type used for groupoid completion (\lk{proposition.2.10.1}{Proposition\nobreakspace 2.10.1\null }) and in later chapters.
Its classical inputs are in \lk{section.A.10}{Section\nobreakspace A.10\null }.

\begin{definition}[Finite CW types of dimension at most $d$]
\label{def:cpd-cw-dimension}
For an integer $d\geq0$, a finite CW complex has \emph{dimension at most $d$} if all its cells have dimension at most $d$; the empty complex has dimension at most $d$ for every $d\geq0$.
A space $X\in\Spa$ \emph{has a finite CW model of dimension at most $d$} if it is equivalent to the homotopy type of such a complex.
\end{definition}

\begin{lemma}[Basic closure and sharp dimension bounds for finite CW types]
\label{lem:cpd-finite-cw-closure}
In the $\infty$-category $\Spa$ of spaces (\lk{definition.2.9.1}{Definition\nobreakspace 2.9.1\null }):
\begin{enumerate}[label=\textup{(\roman*)}]
  \item\ilb{item:cpd-finite-cw-closure-basic}
    Spaces of finite CW homotopy type are closed in $\Spa$ under unions of path components, finite coproducts, finite products, and pushouts.
    Every discrete space of finite CW homotopy type is a finite set.
  \item\ilb{item:cpd-finite-cw-closure-product}
    For all integers $a,b\geq0$, if $X,Y\in\Spa$ have finite CW models of dimensions at most $a$ and $b$, respectively, then $X\times Y$ has a finite CW model of dimension at most $a+b$.
  \item\ilb{item:cpd-finite-cw-closure-pushout}
    For all integers $a,b,c\geq0$, if $K\xleftarrow{f}M\xrightarrow{g}L$ is a span in $\Spa$ with finite CW models for $K$ of dimension at most $a$, for $L$ of dimension at most $b$, and for $M$ of dimension at most $c$, then the pushout $K\amalg_M L$ in $\Spa$ has a finite CW model of dimension at most $\max\{a,b\}$ when $M=\varnothing$ and at most $\max\{a,b,c+1\}$ when $M\neq\varnothing$.
\end{enumerate}
\end{lemma}
\begin{proof}[prf:cpd-finite-cw-closure]
\emph{Assertion~\lk{section*.230}{\textup{{\textup  {(i)}}\null }} for components and coproducts.}
Let $K$ be a finite CW complex.
Every closed cell is path-connected, so each path component of $K$ is a union of closed cells, hence a subcomplex; there are finitely many, and every union of them is a finite subcomplex.
In particular $\pi_0(K)$ is finite, so a discrete space of finite CW homotopy type is a finite set.
A finite topological disjoint union of finite CW complexes is a finite CW complex, and it models the coproduct in $\Spa$ because the singular complex functor preserves coproducts and weak homotopy equivalences \cite[{Corollary~7.5.7.7, \href{https://kerodon.net/tag/03CU}{Tag\nobreakspace 03CU}}]{Lur18}.

\emph{Assertion~\lk{section*.231}{\textup{{\textup  {(ii)}}\null }} and finite products.}
Represent $X$ and $Y$ by finite CW complexes $K$ and $L$ of dimensions at most $a$ and $b$.
If $K$ or $L$ is empty, then $X\times Y\simeq\varnothing$.
Otherwise the product $K\times L$ in the product topology is a finite CW complex with cells $e\times e'$ (\lk{proposition.A.10.5}{Proposition\nobreakspace A.10.5\null }), hence of dimension at most $a+b$, and it models $X\times Y$ in $\Spa$ because the singular complex functor preserves products and weak homotopy equivalences \cite[{Proposition~7.5.4.5, \href{https://kerodon.net/tag/03BA}{Tag\nobreakspace 03BA}}]{Lur18}.
Induction on the number of factors, starting from the empty product $\ast$, gives closure under finite products.

\emph{Assertion~\lk{section*.232}{\textup{{\textup  {(iii)}}\null }} and pushouts.}
If $M=\varnothing$, then $K\amalg_\varnothing L\simeq K\amalg L$, which has a finite CW model of dimension at most $\max\{a,b\}$.
Assume $M\neq\varnothing$, and represent $K$, $L$, $M$ by finite CW complexes of dimensions at most $a$, $b$, $c$.
Since CW complexes are cofibrant and all spaces are fibrant in the Quillen model structure, $f$ and $g$ are represented by continuous maps, which we replace by homotopic cellular maps $f'$ and $g'$ \cite[{Theorem~IV.11.4}]{Bre93}.
Give $[0,1]$ the CW structure with $0$-cells $\{0\},\{1\}$ and one $1$-cell.
By \lk{proposition.A.10.5}{Proposition\nobreakspace A.10.5\null }, $M\times[0,1]$ is a finite CW complex containing $M\times\{0\}$ and $M\times\{1\}$ as subcomplexes, and its remaining cells $e\times(0,1)$ have dimension at most $c+1$.
Glue in two steps: $Z=K\cup_{f'}(M\times[0,1])$ along $M\times\{0\}$, then $D=Z\cup_{g'}L$ along $M\times\{1\}\subseteq Z$.
Then $D$ is a finite CW complex of dimension at most $\max\{a,b,c+1\}$.
Both gluings are pushouts of CW complexes along CW subcomplex inclusions, which are cofibrations, so they are homotopy pushouts \cite[{Proposition~A.2.4.4(i)}]{Lur09}, hence pushouts in $\Spa$ \cite[{Corollary~7.5.7.7, \href{https://kerodon.net/tag/03CU}{Tag\nobreakspace 03CU}}]{Lur18}.
In the first, $M\times\{0\}\to M\times[0,1]$ is an equivalence, so $Z\simeq K$, and under this equivalence $M\times\{1\}\to Z$ is $f'\simeq f$.
The second therefore gives $D\simeq K\amalg_M L$ in $\Spa$.
\end{proof}

\begin{lemma}[Cellular homology vanishing and Euler characteristic]
\label{lem:cpd-cw-euler-characteristic}
Let $Z\in\Spa$ have a finite CW model $K$ of dimension at most $N\geq0$ (\lk{definition.2.9.1}{Definition\nobreakspace 2.9.1\null }), and for each $0\leq q\leq N$ let $a_q$ be the number of $q$-cells of $K$.
Then for every abelian group $A$ and every $q>N$, we have $H_q(Z;A)=0$; in particular, for every prime $r$ and every $q>N$, we have $H_q(Z;\mathbb F_r)=0$.
Moreover, $\bigoplus_{q\geq0}H_q(Z;\Q)$ is finite-dimensional, and the Euler characteristic
\[
  \chi(Z)=\sum_{q=0}^{N}(-1)^q\dim_{\Q}H_q(Z;\Q)=\sum_{q=0}^{N}(-1)^qa_q\in\Z
\]
depends only on the homotopy type of $Z$ and equals the alternating cell count of every finite CW model of $Z$.
\end{lemma}
\begin{proof}[prf:cpd-cw-euler-characteristic]
By \lk{proposition.A.10.4}{Proposition\nobreakspace A.10.4\null }, $H_*(Z;\Z)\cong H_*(K;\Z)$ is the homology of the cellular chain complex $C_*(K)$, with $C_q(K)\cong\Z^{a_q}$ for $0\leq q\leq N$ and $C_q(K)=0$ otherwise.
Hence each $H_q(K;\Z)$ is finitely generated, $H_q(K;\Z)=0$ for $q>N$, and $H_N(K;\Z)=\ker(\partial_N)\subseteq C_N(K)$ is free.
The Universal Coefficient Theorem \cite[{Corollary~V.7.5}]{Bre93}, $H_q(K;A)\cong(H_q(K;\Z)\otimes_\Z A)\oplus\operatorname{Tor}_1^\Z(H_{q-1}(K;\Z),A)$, therefore gives $H_q(Z;A)=0$ for every $q>N$ and every abelian group $A$, in particular for $A=\mathbb F_r$, and $\dim_\Q H_q(Z;\Q)=\operatorname{rank}H_q(K;\Z)<\infty$.
By \lk{proposition.A.10.6}{Proposition\nobreakspace A.10.6\null }, $\sum_q(-1)^q\dim_\Q H_q(Z;\Q)=\sum_q(-1)^q\operatorname{rank}H_q(K;\Z)=\sum_q(-1)^qa_q$.
The left side depends only on the homotopy type of $Z$, so $\chi(Z)$ equals the alternating cell count of every finite CW model of $Z$.
\end{proof}

\begin{lemma}[Finite-group classifying-space and equivariant-splitting obstructions]
\label{lem:cpd-cw-finite-group-obstruction}
Let $G$ be a nontrivial finite discrete group.
\begin{enumerate}[label=\textup{(\roman*)}]
  \item\ilb{item:cpd-cw-finite-group-obstruction-bg}
    No path component of a space of finite CW homotopy type is equivalent to $BG$.
  \item\ilb{item:cpd-cw-finite-group-obstruction-splitting}
    For every $W\in\Fun(BG,\Spa)$ such that $W_{hG}=\colim_{BG}W$ has finite CW homotopy type, $W$ admits no $G$-equivariant coproduct splitting $W\simeq\ast\amalg W'$ in $\Fun(BG,\Spa)$ with the trivial $G$-action on $\ast$.
\end{enumerate}
\end{lemma}
\begin{proof}[prf:cpd-cw-finite-group-obstruction]
\emph{Assertion~\lk{section*.235}{\textup{{\textup  {(i)}}\null }}.}
By \lk{section*.230}{Lemma\nobreakspace 2.9.2\null \nobreakspace\textup{{\textup  {(i)}}\null }}, it suffices to show that $BG$ has no finite CW model.
Suppose $X$ is one; then $X$ is path-connected, $\pi_1(X)\cong G$, and $\pi_k(X)=0$ for $k\geq2$.
As a finite CW complex, $X$ is a Euclidean neighbourhood retract \cite[{Corollary~E.8}]{Bre93}, hence locally contractible \cite[{Appendix~E, p.~536}]{Bre93}, so it is locally path-connected and locally relatively simply connected.
Therefore $X$ has a simply connected universal covering $p\colon\widetilde X\to X$ \cite[{Theorem~III.8.4}]{Bre93} with $\abs{G}$ sheets \cite[{Corollary~III.5.3}]{Bre93}.
By \cite[{Proposition~IV.13.5}]{Bre93}, $\widetilde X$ is a finite CW complex with $\chi(\widetilde X)=\abs{G}\,\chi(X)$.
A covering map is a bundle projection with discrete fibre, hence a fibration (\lk{proposition.A.10.2}{Proposition\nobreakspace A.10.2\null }), so \lk{proposition.A.10.3}{Proposition\nobreakspace A.10.3\null } gives $\pi_k(\widetilde X)\cong\pi_k(X)=0$ for $k\geq2$, and $\widetilde X\simeq\ast$ by Whitehead's theorem \cite[{Corollary~VII.11.14}]{Bre93}.
Hence homotopy invariance of $\chi$ (\lk{lemma.2.9.3}{Lemma\nobreakspace 2.9.3\null }) gives $1=\chi(\ast)=\abs{G}\,\chi(X)$, contradicting $\abs{G}>1$.

\emph{Assertion~\lk{section*.236}{\textup{{\textup  {(ii)}}\null }}.}
Let $W\in\Fun(BG,\Spa)$ be such that $W_{hG}$ has finite CW homotopy type, and suppose for contradiction that there is a $G$-equivariant coproduct splitting $W\simeq\ast\amalg W'$ in $\Fun(BG,\Spa)$ with the trivial $G$-action on $\ast$.
Since $\id_{BG}$ classifies the constant diagram $\ast$, we have $\colim_{BG}(\ast)\simeq BG$ (\lk{section*.3056}{Proposition\nobreakspace A.1.9\null \nobreakspace\textup{{\textup  {(i)}}\null }}).
Because $\colim_{BG}\colon\Fun(BG,\Spa)\to\Spa$ preserves coproducts \cite[{Corollary~7.1.4.28, \href{https://kerodon.net/tag/02KE}{Tag\nobreakspace 02KE}}]{Lur18}, we obtain $W_{hG}\simeq BG\amalg W'_{hG}$.
Since $BG$ is path-connected, it is a path component of $W_{hG}$, contradicting~\lk{section*.235}{\textup{{\textup  {(i)}}\null }}.
\end{proof}

\begin{lemma}[Total spaces of fibrations with finite CW base and fibres]
\label{lem:cpd-cw-fibrations}
Let $p\colon E\to B$ be a morphism in $\Spa$.
If $B$ has finite CW homotopy type and for every $b\in B$ the homotopy fibre $\fib_b(p)$ has finite CW homotopy type, then $E$ has finite CW homotopy type.
\end{lemma}
\begin{proof}[prf:cpd-cw-fibrations]
Represent $B$ by a finite CW complex $K$ and induct on its number $m$ of cells.
By pullback pasting \cite[{Proposition~7.6.2.40, \href{https://kerodon.net/tag/03FZ}{Tag\nobreakspace 03FZ}}]{Lur18}, the pullback of $p$ along each map into $K$ has the same homotopy fibres as $p$ over corresponding points.
If $m=0$, then $E\simeq\varnothing$ by universality of colimits in $\Spa$ \cite[{Corollary~7.7.3.23, \href{https://kerodon.net/tag/05V5}{Tag\nobreakspace 05V5}}]{Lur18}.
If $m\geq1$, choose a cell $e$ of maximal dimension $r$; then $K'=K\setminus e$ is a subcomplex with $m-1$ cells, so $E'=E\times_K K'$ has finite CW homotopy type by induction.
If $r=0$, then $K=K'\amalg\{e\}$ and universality gives $E\simeq E'\amalg\fib_e(p)$, which has finite CW homotopy type by \lk{section*.230}{Lemma\nobreakspace 2.9.2\null \nobreakspace\textup{{\textup  {(i)}}\null }}.
If $r\geq1$, let $\Phi\colon D^r\to K$ be the characteristic map of $e$ and $\varphi=\Phi|_{S^{r-1}}$.
The cell attachment $K=K'\cup_\varphi D^r$ is a pushout along a CW subcomplex inclusion, hence a pushout in $\Spa$ (\cite[{Proposition~A.2.4.4(i)}]{Lur09}, \cite[{Corollary~7.5.7.7, \href{https://kerodon.net/tag/03CU}{Tag\nobreakspace 03CU}}]{Lur18}), and universality of colimits turns it into a pushout
\[
  E\simeq E'\mathop{\amalg}_{E\times_K S^{r-1}}\bigl(E\times_K D^r\bigr).
\]
Since $D^r$ is contractible, $\Phi$ is homotopic to the constant map at $b_0=\Phi(0)$, so pullback pasting gives $E\times_K D^r\simeq F\times D^r$ over $D^r$ with $F=\fib_{b_0}(p)$, and restricting along $S^{r-1}\subseteq D^r$ gives $E\times_K S^{r-1}\simeq F\times S^{r-1}$.
As $D^r$ and $S^{r-1}$ are finite CW complexes, these spaces have finite CW homotopy type by \lk{section*.231}{Lemma\nobreakspace 2.9.2\null \nobreakspace\textup{{\textup  {(ii)}}\null }}, and so does $E$ by \lk{section*.232}{Lemma\nobreakspace 2.9.2\null \nobreakspace\textup{{\textup  {(iii)}}\null }}.
\end{proof}

\begin{construction}[Equivariant poset colimits and Grothendieck constructions]
\label{con:cpd-cw-poset-semidirect}
Let $G$ be a small discrete group acting on a small poset $\cP$ by order-automorphisms.
Write $\cP\rtimes G$ for the Grothendieck construction whose objects are the elements of $\cP$ and whose morphisms $p\to q$ are the elements $g\in G$ satisfying $g\cdot p\leq q$, with composition given by multiplication in $G$.
Write $\pi\colon\cP\rtimes G\to G$ for the projection to the one-object category $G$, whose nerve is $BG=\mathrm{N}(G)$.
For a diagram $F\colon\mathrm{N}(\cP\rtimes G)\to\Spa$, write $\pi_!F\in\Fun(BG,\Spa)$ for its left Kan extension along $\mathrm{N}(\pi)\colon\mathrm{N}(\cP\rtimes G)\to BG$, set $(\colim_{\cP}F)_{hG}:=(\pi_!F)_{hG}$, and for each $p\in\cP$, write $F(p)_{h\operatorname{Stab}_G(p)}$ for the colimit of the restriction of $F$ to $\mathrm{N}(\{p\}\rtimes\operatorname{Stab}_G(p))\hookrightarrow\mathrm{N}(\cP\rtimes G)$.
\end{construction}

\begin{lemma}[Shapiro lemma for homotopy orbits over a transitive orbit]
\label{lem:cpd-cw-shapiro}
Let $G$ be a small discrete group, let $O$ be a transitive left $G$-set, choose $x\in O$, and set $L=\operatorname{Stab}_G(x)\subseteq G$.
Let $p\colon E\to O$ be a morphism in $\Fun(BG,\Spa)$, where $O$ is regarded as a discrete $G$-space.
Then restricting the fibre $E_x=\fib_x(p)$ to its induced $L$-action in $\Fun(BL,\Spa)$ yields a natural equivalence in $\Spa$,
\[
  (E_x)_{hL}\xrightarrow{\ \simeq\ }E_{hG}.
\]
\end{lemma}
\begin{proof}[prf:cpd-cw-shapiro]
View $G$ as a one-object category with nerve $BG$ and $O$ as a functor $G\to\Set\hookrightarrow\Spa$.
Its category of elements is the action groupoid $O\rtimes G$ (\lk{construction.2.9.6}{Construction\nobreakspace 2.9.6\null }, with $O$ discretely ordered), with projection $\pi\colon O\rtimes G\to G$.
By \lk{section*.171}{Lemma\nobreakspace 2.4.9\null \nobreakspace\textup{{\textup  {(ii)}}\null }}, $p\colon E\to O$ corresponds to $\widetilde E=\widetilde\pi^*(E\to O)\in\Fun(\mathrm{N}(O\rtimes G),\Spa)$ with $\widetilde E(x)\simeq E_x$ and $\pi_!\widetilde E\simeq E$; since colimits compose with left Kan extensions, $E_{hG}\simeq\colim_{\mathrm{N}(O\rtimes G)}\widetilde E$.
The functor $j_x\colon L\to O\rtimes G$, $\ast\mapsto x$, $\ell\mapsto\ell$, is fully faithful because $\operatorname{Stab}_G(x)=L$ and essentially surjective because $O$ is transitive, so $\mathrm{N}(j_x)$ is a categorical equivalence and hence cofinal \cite[{Corollary~7.2.1.13, \href{https://kerodon.net/tag/02NC}{Tag\nobreakspace 02NC}}]{Lur18}.
The composite $\widetilde E\circ\mathrm{N}(j_x)$ is $E_x$ with its induced $L$-action, so \cite[{dual of Corollary~7.2.2.3, \href{https://kerodon.net/tag/02XR}{Tag\nobreakspace 02XR}}]{Lur18} gives, naturally in $(E\to O)\in\Fun(BG,\Spa)_{/O}$,
\[
  (E_x)_{hL}=\colim_{BL}\bigl(\widetilde E\circ\mathrm{N}(j_x)\bigr)
  \xrightarrow{\ \simeq\ }\colim_{\mathrm{N}(O\rtimes G)}\widetilde E
  \simeq E_{hG}.
\]
\end{proof}

\begin{corollary}[Diagonal homotopy orbits and subgroup restriction for finite CW types]
\label{cor:cpd-cw-homotopy-orbits}
\begin{enumerate}[label=\textup{(\roman*)}]
  \item\ilb{item:cpd-cw-homotopy-orbits-diagonal}
    For every small discrete group $G$ and all $X,Y\in\Fun(BG,\Spa)$, if $X_{hG}$ and $Y$ have finite CW homotopy type, then $(X\times Y)_{hG}$ with the diagonal $G$-action has finite CW homotopy type.
  \item\ilb{item:cpd-cw-homotopy-orbits-subgroup}
    If $G$ is a finite discrete group, $L\subseteq G$ is a subgroup, and $X\in\Fun(BG,\Spa)$ is such that $X_{hG}$ has finite CW homotopy type, then $X_{hL}$ has finite CW homotopy type.
\end{enumerate}
\end{corollary}
\begin{proof}[prf:cpd-cw-homotopy-orbits]
\emph{Assertion~\lk{section*.240}{\textup{{\textup  {(i)}}\null }}.}
Model $BG$ by the Kan complex $\mathrm{N}(G)$ with unique vertex $\ast$.
Under $BG\cong BG^{\op}$, $g\mapsto g^{-1}$, straightening (dual of \cite[{Proposition~5.1.1.1}]{Lur09}) classifies $X$ and $Y$ by left fibrations $q_X\colon B_X\to BG$ and $q_Y\colon B_Y\to BG$ with fibres $X$ and $Y$ over $\ast$; these are Kan fibrations between Kan complexes \cite[{Corollary~4.4.3.8, \href{https://kerodon.net/tag/01NV}{Tag\nobreakspace 01NV}}]{Lur18}.
Binary products in $\Fun(BG,\Spa)$ are pointwise (dual of \cite[{Proposition~7.1.8.2, \href{https://kerodon.net/tag/05QG}{Tag\nobreakspace 05QG}}]{Lur18}) and straightening preserves them, so $X\times Y$ is classified by $B_X\times_{BG}B_Y\to BG$.
By \lk{proposition.A.1.9}{Proposition\nobreakspace A.1.9\null }, $B_X\simeq X_{hG}$, $B_Y\simeq Y_{hG}$ and $B_X\times_{BG}B_Y\simeq(X\times Y)_{hG}$, and since $q_Y$ is a Kan fibration between Kan complexes, the strict pullback is a pullback in $\Spa$ (dual of \cite[{Proposition~A.2.4.4(i)}]{Lur09} and \cite[{Proposition~7.5.4.5, \href{https://kerodon.net/tag/03BA}{Tag\nobreakspace 03BA}}]{Lur18}).
Hence the fibre of the projection $p_1\colon(X\times Y)_{hG}\to X_{hG}$ over $b$ is $\fib_{q_X(b)}(q_Y)\simeq Y$, as $BG$ is path-connected, and \lk{lemma.2.9.5}{Lemma\nobreakspace 2.9.5\null } shows that $(X\times Y)_{hG}$ has finite CW homotopy type.

\emph{Assertion~\lk{section*.241}{\textup{{\textup  {(ii)}}\null }}.}
Apply \lk{lemma.2.9.7}{Lemma\nobreakspace 2.9.7\null } to the projection $X\times(G/L)\to G/L$ at the coset $L$.
The stabilizer is $L$ and its action on the fibre is the restriction of the action on $X$, so $X_{hL}\simeq(X\times(G/L))_{hG}$.
The finite discrete set $G/L$ is a finite CW complex, so the diagonal assertion gives the result.
\end{proof}

\begin{lemma}[Finite equivariant poset colimits of finite CW types]
\label{lem:cpd-cw-poset-colimits}
Let $G$ be a small discrete group acting on a small poset $\cP$ by order-automorphisms and let $F\colon\mathrm{N}(\cP\rtimes G)\to\Spa$ (\lk{construction.2.9.6}{Construction\nobreakspace 2.9.6\null }).
\begin{enumerate}[label=\textup{(\roman*)}]
  \item\ilb{item:cpd-cw-poset-colimits-identify}
    The value of $\pi_!F$ at the unique object $\ast\in BG$ is equivalent to $\colim_{\cP}(F|_{\mathrm{N}(\cP)})$, and $(\colim_{\cP}F)_{hG}\simeq\colim_{\cP\rtimes G}F$.
  \item\ilb{item:cpd-cw-poset-colimits-cw}
    If $G$ and $\cP$ are finite and for every $p\in\cP$ the space $F(p)_{h\operatorname{Stab}_G(p)}$ has finite CW homotopy type, then $(\colim_{\cP}F)_{hG}$ has finite CW homotopy type.
  \item\ilb{item:cpd-cw-poset-colimits-noneq}
    In particular, for every finite poset $\cP$ and every diagram $F\colon\mathrm{N}(\cP)\to\Spa$ such that for every $p\in\cP$ the space $F(p)$ has finite CW homotopy type, the colimit $\colim_{\cP}F$ has finite CW homotopy type.
\end{enumerate}
\end{lemma}
\begin{proof}[prf:cpd-cw-poset-colimits]
\emph{Assertion~\lk{section*.243}{\textup{{\textup  {(i)}}\null }}.}
Because $\cP\rtimes G$ and $G$ are ordinary categories, $\mathrm{N}(\pi)\colon\mathrm{N}(\cP\rtimes G)\to\mathrm{N}(G)=BG$ is an inner fibration.
For every $p\in\cP$ and every $g\in G$, the morphism $g\colon p\to g\cdot p$ in $\cP\rtimes G$ is an isomorphism with inverse $g^{-1}\colon g\cdot p\to p$, hence $\mathrm{N}(\pi)$-cocartesian \cite[{Proposition~5.1.1.9, \href{https://kerodon.net/tag/01TB}{Tag\nobreakspace 01TB}}]{Lur18}.
Thus $\mathrm{N}(\pi)$ is a cocartesian fibration whose fibre over the unique vertex $\ast\in BG$ is $\mathrm{N}(\cP)$.
Because $\Spa$ admits all small colimits, left Kan extension $\pi_!\colon\Fun(\mathrm{N}(\cP\rtimes G),\Spa)\to\Fun(BG,\Spa)$ exists and is left adjoint to $\pi^*$ \cite[{Corollary~7.3.6.4, \href{https://kerodon.net/tag/030C}{Tag\nobreakspace 030C}}]{Lur18}.
Applying \cite[{Proposition~7.3.4.1, \href{https://kerodon.net/tag/02ZM}{Tag\nobreakspace 02ZM}}]{Lur18} to $\mathrm{N}(\pi)\colon\mathrm{N}(\cP\rtimes G)\to BG$ over $\id_{BG}$ shows that $(\pi_!F)(\ast)$ is the left Kan extension of $F|_{\mathrm{N}(\cP)}$ along $\mathrm{N}(\cP)\to\{\ast\}$, that is, $(\pi_!F)(\ast)\simeq\colim_{\cP}(F|_{\mathrm{N}(\cP)})$.
Moreover, since $\pi^*\circ\const_{BG}=\const_{\cP\rtimes G}$, uniqueness of left adjoints gives
\[
  (\colim_{\cP}F)_{hG}=(\pi_!F)_{hG}=\colim_{BG}(\pi_!F)\simeq\colim_{\cP\rtimes G}F.
\]

\emph{Assertion~\lk{section*.244}{\textup{{\textup  {(ii)}}\null }}.}
We prove by induction on $\#\cP\geq0$ that for every finite discrete group $G$ acting on a finite poset $\cP$ by order-automorphisms and every diagram $F\colon\mathrm{N}(\cP\rtimes G)\to\Spa$ such that for every $p\in\cP$ the space $F(p)_{h\operatorname{Stab}_G(p)}$ has finite CW homotopy type, the space $\colim_{\cP\rtimes G}F\simeq(\colim_{\cP}F)_{hG}$ has finite CW homotopy type.
For the base case $\#\cP=0$, we have $\cP=\varnothing$ and $\varnothing\rtimes G=\varnothing$, so $(\colim_\varnothing F)_{hG}\simeq\colim_\varnothing F\simeq\varnothing$, a finite CW complex.

Assume $\#\cP\geq1$ and that the claim holds for all finite posets of cardinality less than $\#\cP$.
Choose a maximal element $m\in\cP$, and set $O=G\cdot m\subseteq\cP$, $K=\operatorname{Stab}_G(m)\subseteq G$, and $\cP'=\cP\setminus O$.
Because $G$ acts by order-automorphisms, $O$ is a $G$-invariant antichain of maximal elements of $\cP$, and $\cP'$ is $G$-invariant with $\#\cP'<\#\cP$.

\emph{Step~1: simplicial-set pushout for peeling the maximal orbit $O$.}
Define the $G$-posets
\[
  \widetilde{\cP}_{<O}=\bigl\{(o,x)\in O\times\cP : x<o\bigr\},
  \qquad
  \widetilde{\cP}_{\leq O}=\bigl\{(o,x)\in O\times\cP : x\leq o\bigr\},
\]
ordered by $(o,x)\leq(o',x')$ if and only if $o=o'$ and $x\leq x'$, with $G$-action $g\cdot(o,x)=(g\cdot o,g\cdot x)$.
Projection $(o,x)\mapsto x$ and the inclusions define a commutative square of $G$-posets and hence a commutative square in $\sSet$:
\[
  \dg{48}{163.95404pt}{27.60242pt}{27.60242pt}
\]
We verify that this square is a pushout in $\sSet$ along the horizontal monomorphism.
Fix a simplicial degree $k\geq0$.
For every tuple $(g_1,\ldots,g_k)\in G^k$ and every $0\leq i\leq k$, set $u_i=g_k\cdots g_{i+1}$, with $u_k=1$.
\begin{enumerate}[label=\textup{(\arabic*)}]
  \item
    Let $\tilde\sigma=((o_0,x_0)\xrightarrow{g_1}\cdots\xrightarrow{g_k}(o_k,x_k))$ be a $k$-simplex of $\mathrm{N}(\widetilde{\cP}_{\leq O}\rtimes G)$.
    For every $0\leq i\leq k$, we have $x_i\leq o_i\in O$; since every element of $O$ is maximal in $\cP$, we have $x_i<o_i$ if and only if $x_i\notin O$.
    Hence $\tilde\sigma$ maps into $\mathrm{N}(\cP'\rtimes G)$ if and only if $\tilde\sigma\in\mathrm{N}(\widetilde{\cP}_{<O}\rtimes G)$.
  \item
    Let $\sigma=(x_0\xrightarrow{g_1}\cdots\xrightarrow{g_k}x_k)$ be a $k$-simplex of $\mathrm{N}(\cP\rtimes G)$.
    Order-preservation of $G$ implies that for every $0\leq i\leq k$, $u_i\cdot x_i\leq x_k$.
    If there exists $0\leq j\leq k$ with $x_j\in O$, then $u_j\cdot x_j\in O$ is maximal in $\cP$, so $x_k=u_j\cdot x_j\in O$; thus $\sigma\notin\mathrm{N}(\cP'\rtimes G)$ if and only if $x_k\in O$.
    Suppose $x_k\in O$.
    For each $0\leq i\leq k$, set $o_i=u_i^{-1}\cdot x_k\in O$; then $x_i\leq o_i$, and for each $1\leq i\leq k$, $g_i\cdot o_{i-1}=g_iu_{i-1}^{-1}\cdot x_k=u_i^{-1}\cdot x_k=o_i$.
    Hence $\tilde\sigma=((o_0,x_0)\xrightarrow{g_1}\cdots\xrightarrow{g_k}(o_k,x_k))$ is a $k$-simplex of $\mathrm{N}(\widetilde{\cP}_{\leq O}\rtimes G)\setminus\mathrm{N}(\widetilde{\cP}_{<O}\rtimes G)$ mapping to $\sigma$.
    Conversely, every $k$-simplex $((o'_0,x_0)\xrightarrow{g_1}\cdots\xrightarrow{g_k}(o'_k,x_k))$ of $\mathrm{N}(\widetilde{\cP}_{\leq O}\rtimes G)$ mapping to $\sigma$ satisfies $x_k\leq o'_k$, so $o'_k=x_k$ by maximality of $x_k\in O$; for every $0\leq i\leq k$, the relations $g_j\cdot o'_{j-1}=o'_j$ ($i<j\leq k$) then force $o'_i=u_i^{-1}\cdot x_k=o_i$.
    Thus $\mathrm{N}(\widetilde{\cP}_{\leq O}\rtimes G)\setminus\mathrm{N}(\widetilde{\cP}_{<O}\rtimes G)$ maps bijectively onto $\mathrm{N}(\cP\rtimes G)\setminus\mathrm{N}(\cP'\rtimes G)$.
\end{enumerate}
Therefore the square is a pushout in $\sSet$ along a monomorphism, so \lk{proposition.A.1.7}{Proposition\nobreakspace A.1.7\null } yields the pushout in $\Spa$:
\[
  \colim_{\cP\rtimes G}F
  \simeq
  \bigl(\colim_{\cP'\rtimes G}F\bigr)
  \mathop{\amalg}_{\colim_{\widetilde{\cP}_{<O}\rtimes G}F}
  \bigl(\colim_{\widetilde{\cP}_{\leq O}\rtimes G}F\bigr).
\]

\emph{Step~2: reduction to $K$-orbits.}
Set $\cP_{<m}=\{x\in\cP : x<m\}$ and $\cP_{\leq m}=\{x\in\cP : x\leq m\}$.
For $\cQ_m\in\{\cP_{<m},\cP_{\leq m}\}$ and the corresponding $\widetilde{\cQ}\in\{\widetilde{\cP}_{<O},\widetilde{\cP}_{\leq O}\}$, let $q\colon\widetilde{\cQ}\to O$ be projection onto the first coordinate, and write $r=q\rtimes G$.
The nerve of $r$ is a cocartesian fibration since $g\colon(o,x)\to(g\cdot o,g\cdot x)$ is an isomorphism lifting the arrow $g\colon o\to g\cdot o$.
Under \lk{section*.171}{Lemma\nobreakspace 2.4.9\null \nobreakspace\textup{{\textup  {(ii)}}\null }}, the diagram $r_!F$ on $\mathrm{N}(O\rtimes G)$ corresponds to a $G$-space over $O$ with underlying $G$-space $\pi_{\widetilde{\cQ},!}F$.
The restriction of $r_!F$ along $K\to O\rtimes G$ at $m$ is $\pi_{\cQ_m,!}(F|_{\cQ_m\rtimes K})$ by cocartesian base change \cite[{Proposition~7.3.4.1, \href{https://kerodon.net/tag/02ZM}{Tag\nobreakspace 02ZM}}]{Lur18}, since the pullback of $r$ along $K\to O\rtimes G$ is $\cQ_m\rtimes K\to K$.
By \lk{lemma.2.9.7}{Lemma\nobreakspace 2.9.7\null } and~\lk{section*.243}{\textup{{\textup  {(i)}}\null }}, the inclusion $\cQ_m\rtimes K\to\widetilde{\cQ}\rtimes G$ therefore induces the equivalence
\[
  (\colim_{\cQ_m}F)_{hK}\xrightarrow{\simeq}\colim_{\widetilde{\cQ}\rtimes G}F.
\]
The inclusions commute with $\cP_{<m}\rtimes K\hookrightarrow\cP_{\leq m}\rtimes K$ and compose with $\widetilde{\cQ}\rtimes G\to\cP\rtimes G$ to give the inclusions $\cQ_m\rtimes K\hookrightarrow\cP\rtimes G$.

The $K$-equivariant inclusion $\{m\}\hookrightarrow\cP_{\leq m}$ induces a map from $F(m)$ to the left Kan extension along $\cP_{\leq m}\rtimes K\to BK$, as $K$-spaces.
Its underlying map is $F(m)\to\colim_{\cP_{\leq m}}F$ by~\lk{section*.243}{\textup{{\textup  {(i)}}\null }}. It is an equivalence since $m$ is terminal in $\cP_{\leq m}$.
Taking $K$-homotopy orbits gives $\colim_{\cP_{\leq m}\rtimes K}F\simeq F(m)_{hK}$.

\emph{Step~3: $(\colim_{\cP}F)_{hG}$ has finite CW homotopy type.}
Combining Step~2 with~\lk{section*.243}{\textup{{\textup  {(i)}}\null }} rewrites the pushout of Step~1 in $\Spa$ as
\[
  (\colim_{\cP}F)_{hG}
  \simeq
  (\colim_{\cP'}F)_{hG}
  \mathop{\amalg}_{(\colim_{\cP_{<m}}F)_{hK}}
  F(m)_{hK}.
\]
For every $p\in\cP'$, the stabilizer $\operatorname{Stab}_G(p)$ is unchanged and $\#\cP'<\#\cP$, so $(\colim_{\cP'}F)_{hG}$ has finite CW homotopy type by the induction hypothesis.
For every $p\in\cP_{<m}$, the stabilizer $\operatorname{Stab}_K(p)$ is a subgroup of the finite group $\operatorname{Stab}_G(p)$, so $F(p)_{h\operatorname{Stab}_K(p)}$ has finite CW homotopy type by \lk{section*.241}{Corollary\nobreakspace 2.9.8\null \nobreakspace\textup{{\textup  {(ii)}}\null }}; since $\#\cP_{<m}<\#\cP$, the induction hypothesis shows that $(\colim_{\cP_{<m}}F)_{hK}$ has finite CW homotopy type.
By hypothesis, $F(m)_{hK}=F(m)_{h\operatorname{Stab}_G(m)}$ has finite CW homotopy type.
Applying \lk{section*.232}{Lemma\nobreakspace 2.9.2\null \nobreakspace\textup{{\textup  {(iii)}}\null }} to the pushout above shows that $(\colim_{\cP}F)_{hG}$ has finite CW homotopy type.
This completes the induction.

\emph{Assertion~\lk{section*.245}{\textup{{\textup  {(iii)}}\null }}.}
Taking $G=\{1\}$ in~\lk{section*.244}{\textup{{\textup  {(ii)}}\null }} yields the non-equivariant specialization.
\end{proof}

\section{Groupoid completion of free categories}\label{sec:cpd-groupoid}

The groupoid completion of a free category $\Free X$ is built inductively from its generator spaces by attaching products with $k$-disks along $(k-1)$-spheres, preserving finite-dimensional rational homology and finite CW homotopy type (\lk{proposition.2.10.1}{Proposition\nobreakspace 2.10.1\null }).

\begin{proposition}[Groupoid completion of free categories]
\label{prop:cpd-groupoid-completion}
Let $n\geq0$ and let $X\in\Cpd_n$, with groupoid completion $\abs{-}\colon\Catn{n}\to\Spa$ (\lk{notation.1.1.31}{Notation\nobreakspace 1.1.31\null }).
\begin{enumerate}[label=\textup{(\roman*)}]
  \item\ilb{item:cpd-groupoid-completion-skeletal-pushout-formula}
    There is an equivalence $\abs{\Free(X_{\leq0})}\simeq\Gen_0(X)$, and for every $1\leq k\leq n$ there is a pushout in $\Spa$
    \[
      \abs{\Free(X_{\leq k})}\simeq
      \abs{\Free(X_{\leq k-1})}\mathop{\amalg}_{\Gen_k(X)\times S^{k-1}}\bigl(\Gen_k(X)\times D^k\bigr),
    \]
    where the attaching map is the transpose of
    \[
      \Gen_k(X)\xrightarrow{\ \partial_k\ }\Map\bigl(\partial c_k,\Free(X_{\leq k-1})\bigr)\xrightarrow{\ \abs{-}\ }\Map_{\Spa}\bigl(S^{k-1},\abs{\Free(X_{\leq k-1})}\bigr)
    \]
    under $\abs{\partial c_k}\simeq S^{k-1}$ and $\abs{c_k}\simeq D^k\simeq\ast$.
  \item\ilb{item:cpd-groupoid-completion-cofibre}
    For every $1\leq k\leq n$, the homotopy cofibre of $\abs{\Free(X_{\leq k-1})}\to\abs{\Free(X_{\leq k})}$ is $\Gen_k(X)_+\wedge S^k$, where $(-)_+$ adjoins a disjoint basepoint.
  \item\ilb{item:cpd-groupoid-completion-rational-homology-bounds}
    If every generator space $\Gen_k(X)$ ($0\leq k\leq n$) has finite-dimensional total rational homology $\bigoplus_{i\geq0}H_i(\Gen_k(X);\Q)$, then so does $\abs{\Free X}$.
  \item\ilb{item:cpd-groupoid-completion-finite-cw}
    If every generator space $\Gen_k(X)$ ($0\leq k\leq n$) has finite CW homotopy type, then so does $\abs{\Free X}$.
\end{enumerate}
\end{proposition}
\begin{proof}[prf:cpd-groupoid-completion]
\emph{Assertions~\lk{section*.247}{\textup{{\textup  {(i)}}\null }} and~\lk{section*.248}{\textup{{\textup  {(ii)}}\null }}.}
As a left adjoint (\lk{notation.1.1.31}{Notation\nobreakspace 1.1.31\null }), $\abs{-}$ preserves small colimits \cite[{Corollary~7.1.4.28, \href{https://kerodon.net/tag/02KE}{Tag\nobreakspace 02KE}}]{Lur18} and hence preserves tensors with spaces $E\times C=\operatorname*{colim}_{E}C$ (\lk{lemma.1.1.9}{Lemma\nobreakspace 1.1.9\null }).
By \lk{section*.55}{Proposition\nobreakspace 1.1.24\null \nobreakspace\textup{{\textup  {(ii)}}\null }} and \lk{section*.57}{Lemma\nobreakspace 1.1.27\null \nobreakspace\textup{{\textup  {(i)}}\null }}, $\abs{c_k}\simeq c_0\simeq\ast$, and the globe boundary pushouts give $\abs{\partial c_1}\simeq S^0$ and $\abs{\partial c_k}\simeq\ast\amalg_{\abs{\partial c_{k-1}}}\ast\simeq S^{k-1}$ for $k\geq2$.
Thus $\abs{\partial c_k\to c_k}$ is equivalent to the sphere inclusion $S^{k-1}\to D^k$.
At $k=0$, $\abs{\Free(X_{\leq0})}\simeq\Gen_0(X)$.
Applying $\abs{-}$ to each defining attachment of \lk{definition.2.1.2}{Definition\nobreakspace 2.1.2\null } gives the pushout and its attaching map in~\lk{section*.247}{\textup{{\textup  {(i)}}\null }}, since the dimension inclusions preserve small colimits by \lk{section*.70}{Lemma\nobreakspace 1.1.29\null \nobreakspace\textup{{\textup  {(i)}}\null }}.
Writing $E=\Gen_k(X)$ and collapsing $\abs{\Free(X_{\leq k-1})}$ to $\ast$ gives the pushout $\ast\amalg_{E\times S^{k-1}}(E\times D^k)$ in $\Spa$, pointed by the map from $\ast$.
As a pointed space it is equivalent to $E_+\wedge S^k$, which proves~\lk{section*.248}{\textup{{\textup  {(ii)}}\null }}.

\emph{Assertion~\lk{section*.249}{\textup{{\textup  {(iii)}}\null }}.}
We induct on $0\leq k\leq n$.
For the base case $k=0$, $\abs{\Free(X_{\leq0})}\simeq\Gen_0(X)$ has finite-dimensional total rational homology by hypothesis.
Fix $1\leq k\leq n$ and set $A=\abs{\Free(X_{\leq k-1})}$, $E=\Gen_k(X)$, and $Y=\abs{\Free(X_{\leq k})}\simeq A\amalg_{E\times S^{k-1}}(E\times D^k)$ along the attaching map $g\colon E\times S^{k-1}\to A$, with pushout leg $i\colon A\to Y$.
If $E=\varnothing$, then $Y\simeq A$ has finite-dimensional total rational homology by the induction hypothesis; note that $E=\varnothing$ whenever $A=\varnothing$, because $S^{k-1}\neq\varnothing$ for $k\geq1$.
Assume $E\neq\varnothing$, hence $A\neq\varnothing$.
By~\lk{section*.248}{\textup{{\textup  {(ii)}}\null }}, replacing $i$ by the closed mapping-cylinder cofibration $A\to M_i$ with quotient $C_i\simeq E_+\wedge S^k$ yields the long exact sequence in rational singular homology
\[
  \cdots\longrightarrow H_q(A;\Q)\longrightarrow H_q(Y;\Q)\longrightarrow\widetilde H_q(E_+\wedge S^k;\Q)\longrightarrow H_{q-1}(A;\Q)\longrightarrow\cdots
\]
(\cite[{Definition~IV.6.1}]{Bre93}, \cite[{\S VII.1 and Theorem~VII.1.6}]{Bre93}, \cite[{Corollary~VII.1.7}]{Bre93}).
Since $E\times S^{k-1}\to E\times D^k$ is a closed cofibration \cite[{Theorem~VII.1.3 and Corollary~VII.1.4}]{Bre93} with quotient $E_+\wedge S^k$, the quotient isomorphism \cite[{Corollary~VII.1.7}]{Bre93}, the relative K\"unneth theorem over $\Q$ \cite[{\S VI.1}]{Bre93}, and $H_*(D^k,S^{k-1};\Q)\cong\Q$ concentrated in degree $k$ \cite[{Theorem~IV.6.6}]{Bre93} identify
\[
  \widetilde H_q(E_+\wedge S^k;\Q)
  \cong H_q(E\times D^k,E\times S^{k-1};\Q)
  \cong H_{q-k}(E;\Q),
\]
which vanishes for $q<k$.
Exactness gives $\dim_{\Q}H_q(Y;\Q)\leq\dim_{\Q}H_q(A;\Q)+\dim_{\Q}H_{q-k}(E;\Q)$, so $Y$ has finite-dimensional total rational homology.
This completes the induction and proves~\lk{section*.249}{\textup{{\textup  {(iii)}}\null }}.

\emph{Assertion~\lk{section*.250}{\textup{{\textup  {(iv)}}\null }}.}
We induct on $0\leq k\leq n$.
For the base case $k=0$, $\abs{\Free(X_{\leq0})}\simeq\Gen_0(X)$ has finite CW homotopy type by hypothesis.
For $1\leq k\leq n$, set $A=\abs{\Free(X_{\leq k-1})}$, $E=\Gen_k(X)$, and $Y=\abs{\Free(X_{\leq k})}\simeq A\amalg_{E\times S^{k-1}}(E\times D^k)$.
Because $S^{k-1}$ is a finite CW complex (two $0$-cells for $k=1$; one $0$-cell and one $(k-1)$-cell for $k\geq2$) and $D^k\simeq\ast$ is a finite CW complex, \lk{section*.231}{Lemma\nobreakspace 2.9.2\null \nobreakspace\textup{{\textup  {(ii)}}\null }} and \lk{section*.232}{Lemma\nobreakspace 2.9.2\null \nobreakspace\textup{{\textup  {(iii)}}\null }} show that $E\times S^{k-1}$, $E\times D^k$, and the pushout $Y\simeq A\amalg_{E\times S^{k-1}}(E\times D^k)$ have finite CW homotopy type.
This completes the induction and proves~\lk{section*.250}{\textup{{\textup  {(iv)}}\null }}.
\end{proof}

\endgroup 
\begingroup 
\nn{}

\chapter{Molecules and atoms}\label{chap:mola-molecules}

For a free $(\infty,n)$-category $D$, let $\Mol(D)$ be the $\infty$-category of active functors $D\actto E$ into free categories (\lk{definition.3.1.1}{Definition\nobreakspace 3.1.1\null }).
It satisfies descent: for every small colimit diagram in $\Catn{n}$ whose terms $X_i$ and colimit are free, $\Mol(\colim_{i\in I}X_i)\simeq\lim_{i\in I^{\op}}\Mol(X_i)$ (\lk{theorem.3.2.3}{Theorem\nobreakspace 3.2.3\null }).
For $n\geq1$, descent gives $\partial\Mol_n\simeq\Mol_{n-1}\times_{\partial\Mol_{n-1}}\Mol_{n-1}$ (\lk{section*.276}{Theorem\nobreakspace 3.2.3\null \nobreakspace\textup{{\textup  {(ii)}}\null }}).
For $n\geq1$, $\walkingid^*\colon\Mol_{n-1}\hookrightarrow\Mol_n$ is fully faithful with essential image a cosieve (\lk{section*.278}{Theorem\nobreakspace 3.2.3\null \nobreakspace\textup{{\textup  {(iv)}}\null }}).
For $0\leq i<n$, composition $\circ_i\colon\Mol_n\times_{\Mol_i}\Mol_n\to\Mol_n$ is a left fibration (\lk{section*.277}{Theorem\nobreakspace 3.2.3\null \nobreakspace\textup{{\textup  {(iii)}}\null }}).
Attaching a single top cell along a profile gives a fully faithful left adjoint $\At\dashv\partial$ (\lk{definition.3.3.1}{Definition\nobreakspace 3.3.1\null }, \lk{theorem.3.3.3}{Theorem\nobreakspace 3.3.3\null }).
Every molecule is generated from atoms and identity molecules by binary composition (\lk{theorem.3.3.7}{Theorem\nobreakspace 3.3.7\null }).
Restricted Yoneda identifies computads with presheaves on atoms, $\Cpd_n\simeq\PSh(\Atom_n)$ (\lk{theorem.3.3.12}{Theorem\nobreakspace 3.3.12\null }).
For every $n$-molecule $P$, the space $\Gen_n(P)$ is finite discrete, and for $0\leq k<n$ the space $\Gen_k(P)$ has the homotopy type of a finite CW complex of dimension at most $n-k-1$ (\lk{theorem.3.4.7}{Theorem\nobreakspace 3.4.7\null }).
For $n\geq1$, the directed incidence graph of every $n$-molecule is acyclic (\lk{theorem.3.4.7}{Theorem\nobreakspace 3.4.7\null }).

This chapter relies on \lk{section.A.1}{Section\nobreakspace A.1\null } of the literature appendix.

\section{Molecules and support transport}\label{sec:mola-molecules}

\begin{definition}[Molecules, marks, and profiles]
\label{def:mola-molecules}
Let $n\geq0$ and let $D\in\Free_n$ (\lk{definition.2.1.5}{Definition\nobreakspace 2.1.5\null }).
The $\infty$-category of \emph{molecules under $D$} is the full subcategory
\[
  \Mol(D)=(\Free_n)^{\Act}_{D/}\hookrightarrow(\Free_n)_{D/}
\]
spanned by the active functors $a\colon D\actto E$ with $E\in\Free_n$ (\lk{definition.1.2.13}{Definition\nobreakspace 1.2.13\null }).
Write $\Mol(D)_k=\Fun([k],\Mol(D))^{\simeq}$ for $k\geq0$ (\lk{notation.1.1.2}{Notation\nobreakspace 1.1.2\null }).

An \emph{$n$-molecule} is an object $(P,p)=(c_n\xactto[p]P)$ of $\Mol_n=\Mol(c_n)$ (\lk{lemma.2.1.9}{Lemma\nobreakspace 2.1.9\null }), whose active functor $p\colon c_n\actto P$ is its \emph{mark}; we write $P$ when $p$ is understood.
The $\infty$-category of \emph{$n$-profiles} is $\partial\Mol_n=\Mol(\partial c_n)$ (\lk{notation.1.1.26}{Notation\nobreakspace 1.1.26\null }, \lk{lemma.2.1.9}{Lemma\nobreakspace 2.1.9\null }).
\end{definition}

\begin{notation}[Active arrows]
\label{not:mola-active-arrows}
Let $n\geq0$.
Write $\cA_n=\Fun([1],\Free_n)^{\Act}\hookrightarrow\Fun([1],\Free_n)$ for the full subcategory spanned by the active functors between free categories.
Write $\Fun'([2],\Free_n)\hookrightarrow\Fun([2],\Free_n)$ for the full subcategory of $\Fun'([2],\Catn{n})$ (\lk{section*.88}{Proposition\nobreakspace 1.2.15\null \nobreakspace\textup{{\textup  {(vi)}}\null }}) spanned by active-then-inert composable pairs of functors between free categories.
\end{notation}

\needspace{12\baselineskip}
\begin{lemma}[Cartesian source transport]
\label{lem:mola-cartesian-transport}
Let $n\geq0$.
Source evaluation $\ev_0\colon\cA_n\to\Free_n$ (\lk{notation.3.1.2}{Notation\nobreakspace 3.1.2\null }) is a cartesian fibration whose fibre over $D\in\Free_n$ is $\Mol(D)$ (\lk{definition.3.1.1}{Definition\nobreakspace 3.1.1\null }).
A morphism of $\cA_n$, represented by a commutative square
\[
  \dg{49}{71.37563pt}{29.30786pt}{29.53876pt}
\]
in $\Free_n$ with $a,a'\in\Act$, is $\ev_0$-cartesian if and only if $m\in\Inert$.
\end{lemma}
\begin{proof}[prf:mola-cartesian-transport]
By \lk{corollary.2.6.8}{Corollary\nobreakspace 2.6.8\null }, $(\Inert^{\op},\Act^{\op})$ is a factorization system on $\Free_n^{\op}$.
Applying \cite[{Proposition~2.2.2}]{BHS25} (cf.~\cite[{Proposition~7.3 and Remark~7.5}]{CH21}) to $\id_{\Free_n^{\op}}$ shows that target evaluation
\[
  \ev_1\colon\Fun([1],\Free_n^{\op})^{\Act^{\op}}\longrightarrow\Free_n^{\op}
\]
is a cocartesian fibration whose cocartesian morphisms have left vertical arrow in $\Inert^{\op}$.
Passing to opposite $\infty$-categories under $[1]^{\op}\cong[1]$ identifies this fibration with $\ev_0\colon\cA_n\to\Free_n$, whose cartesian morphisms are therefore the squares $(g,m)$ with $m\in\Inert$.
Its fibre over $D\in\Free_n$ is $\Mol(D)$ (\cite[{Theorem~4.6.4.19, \href{https://kerodon.net/tag/01KU}{Tag\nobreakspace 01KU}}]{Lur18}, \lk{notation.3.1.2}{Notation\nobreakspace 3.1.2\null }, \lk{definition.3.1.1}{Definition\nobreakspace 3.1.1\null }).
\end{proof}

\begin{definition}[Restriction of molecules]
\label{def:mola-restriction}
Let $n\geq0$.
In the shifted universe pair (\lk{convention.1.1.1}{Convention\nobreakspace 1.1.1\null }), the straightening (\cite[{Theorem~3.2.0.1}]{Lur09}) of the cartesian fibration $\ev_0\colon\cA_n\to\Free_n$ (\lk{lemma.3.1.3}{Lemma\nobreakspace 3.1.3\null }) is denoted
\[
  \Mol\colon\Free_n^{\op}\longrightarrow\widehat{\Cat}_\infty.
\]
For a functor $g\colon D'\to D$ in $\Free_n$, the induced functor $g^!=\Mol(g)\colon\Mol(D)\to\Mol(D')$ is called \emph{restriction} along $g$.
\end{definition}

\begin{lemma}[Restriction is the active part of the support]
\label{lem:mola-restriction-formula}
Let $n\geq0$, let $g\colon D'\to D$ be a functor in $\Free_n$, let $(E,a)\in\Mol(D)$, and let $D'\xactto[s_{a\circ g}]\Supp(a\circ g)\xinertto[j_{a\circ g}]E$ be a support of $a\circ g$ (\lk{definition.1.3.1}{Definition\nobreakspace 1.3.1\null }, \lk{corollary.2.6.8}{Corollary\nobreakspace 2.6.8\null }).
Then $g^!(E,a)\simeq(\Supp(a\circ g),s_{a\circ g})$ (\lk{definition.3.1.4}{Definition\nobreakspace 3.1.4\null }).
If $g$ is active, then $g^!\colon\Mol(D)\to\Mol(D')$ is equivalent to precomposition $g^*$, sending $(E,a)\mapsto(E,a\circ g)$.
\end{lemma}
\begin{proof}[prf:mola-restriction-formula]
The support square $(g,j_{a\circ g})\colon(\Supp(a\circ g),s_{a\circ g})\to(E,a)$ has $j_{a\circ g}\in\Inert$ and is therefore $\ev_0$-cartesian (\lk{lemma.3.1.3}{Lemma\nobreakspace 3.1.3\null }), giving $g^!(E,a)\simeq(\Supp(a\circ g),s_{a\circ g})$.
When $g\in\Act$, viewing $g$ as a diagram $\Delta^1\to\Free_n$ and restricting a section of the trivial Kan fibration $(\Free_n)_{g/}\xrightarrow{\simeq}(\Free_n)_{D/}$ \cite[{Proposition~4.3.6.13, \href{https://kerodon.net/tag/01C1}{Tag\nobreakspace 01C1}}]{Lur18} to $\Mol(D)$ yields a functor $\Mol(D)\times\Delta^1\to\cA_n$ over $g$ from $g^*$ to the fibre inclusion $\Mol(D)\hookrightarrow\cA_n$ whose edges $(g,\id_E)$ are $\ev_0$-cartesian (\lk{section*.84}{Proposition\nobreakspace 1.2.15\null \nobreakspace\textup{{\textup  {(ii)}}\null }}, \lk{lemma.3.1.3}{Lemma\nobreakspace 3.1.3\null }), identifying $g^!\simeq g^*$.
\end{proof}

\begin{lemma}[Restriction on mapping spaces]
\label{lem:mola-restriction-mapping-spaces}
Let $n\geq0$, let $g\colon D'\to D$ be a functor in $\Free_n$, let $(E_1,b_1),(E_2,b_2)\in\Mol(D)$, and let $(F_i,a_i,m_i)$ be a support of $b_ig$ for $i=1,2$.
Then there is a commutative triangle of mapping spaces
\[
  \dg{50}{350.32193pt}{35.77457pt}{32.9252pt}
\]
in which $g^*$ is precomposition with $g$ on the undercategories $(\Free_n)_{D/}\to(\Free_n)_{D'/}$ and $(m_2)_*$ is an equivalence.
In particular, for every $\psi\colon(E_1,b_1)\to(E_2,b_2)$ in $\Mol(D)$, $g^!\psi$ is characterized up to contractible choice by $m_2\circ g^!\psi\simeq\psi\circ m_1$ under $D'$, and $g^!\psi$ is an equivalence if and only if $\psi\circ m_1$ is inert.
\end{lemma}
\begin{proof}[prf:mola-restriction-mapping-spaces]
The squares $(g,m_i)\colon(F_i,a_i)\to(E_i,b_i)$ ($i=1,2$) are $\ev_0$-cartesian lifts of $g$ (\lk{lemma.3.1.3}{Lemma\nobreakspace 3.1.3\null }).
By \cite[{Proposition~5.1.2.1, \href{https://kerodon.net/tag/01TL}{Tag\nobreakspace 01TL}}]{Lur18} applied to $(g,m_2)$, postcomposition identifies $\Map_{\Mol(D')}((F_1,a_1),(F_2,a_2))$ with
\begin{equations*}[l]
  \fib_g\bigl(\Map_{\cA_n}((F_1,a_1),(E_2,b_2))\to\Map(D',D)\bigr)\\
  \qquad\simeq\Map_{(\Free_n)_{D'/}}\bigl((F_1,a_1),(E_2,b_2g)\bigr)
\end{equations*}
via $(m_2)_*$ \cite[{Corollary~4.6.8.18, \href{https://kerodon.net/tag/02R3}{Tag\nobreakspace 02R3}}]{Lur18}, and cartesian transport satisfies $(m_2)_*\circ g^!\simeq m_1^*\circ g^*$.
Thus $m_2\circ g^!\psi\simeq\psi\circ m_1$ under $D'$.
The relation $g^!\psi\circ a_1\simeq a_2$ with $a_1,a_2\in\Act$ makes $g^!\psi$ active by left cancellation. Since moreover $m_2\in\Inert$, $g^!\psi$ is an equivalence if and only if $\psi\circ m_1\in\Inert$ (\lk{proposition.1.2.15}{Proposition\nobreakspace 1.2.15\null }\lk{section*.84}{\textup{{\textup  {(ii)}}\null }}, \lk{section*.86}{\textup{{\textup  {(iv)}}\null }}, \lk{section*.87}{\textup{{\textup  {(v)}}\null }}).
\end{proof}

\begin{construction}[Composition along a diagram]
\label{con:mola-diagram-composition}
Let $n\geq0$, let $D\in\Free_n$, let $J$ be a small $\infty$-category, and let $X\colon J\to(\Free_n)_{/D}$, $j\mapsto(X_j,g_j\colon X_j\to D)$, be a diagram.
Write $X$ also for its underlying diagram in $\Free_n$, and $g\colon X\Rightarrow\const_D$ for its cocone.
Choose a section of the trivial Kan fibration
\[
  \Fun([2],\Free_n)\xrightarrow{\ \simeq\ }\Fun([1],\Free_n)\mathop{\times}_{\Free_n}\Fun([1],\Free_n)
\]
given by restriction to the spine (\cite[{Theorem~1.5.6.1, \href{https://kerodon.net/tag/0079}{Tag\nobreakspace 0079}}]{Lur18}).
On the fibres over $D$ at the vertex $1\in[2]$ (\cite[{Theorem~4.6.4.19, \href{https://kerodon.net/tag/01KU}{Tag\nobreakspace 01KU}}]{Lur18}), this section followed by $d_1$ is a composition functor
\[
  (\Free_n)_{/D}\times(\Free_n)_{D/}\longrightarrow\Fun([1],\Free_n),
  \qquad (h,a)\longmapsto a\circ h.
\]
Precomposing it with $X\times\mathrm{incl}\colon J\times\Mol(D)\to(\Free_n)_{/D}\times(\Free_n)_{D/}$ and transposing defines the \emph{composition functor along $X$},
\[
  \Phi_X\colon\Mol(D)\longrightarrow\Fun\bigl(J,\Fun([1],\Free_n)\bigr),
  \qquad (E,a)\longmapsto\bigl(a\circ g\colon X\Rightarrow\const_E\bigr).
\]
\end{construction}

\begin{lemma}[Restriction along a diagram is computed by objectwise supports]
\label{lem:mola-restriction-functorial}
Let $X\colon J\to(\Free_n)_{/D}$, $g\colon X\Rightarrow\const_D$ and $\Phi_X$ be as in \lk{construction.3.1.7}{Construction\nobreakspace 3.1.7\null }.
The space of pairs consisting of a functor $\widetilde\Phi$ and a natural equivalence $\eta$ (\lk{notation.3.1.2}{Notation\nobreakspace 3.1.2\null }),
\[
  \widetilde\Phi\colon\Mol(D)\longrightarrow\Fun\bigl(J,\Fun'([2],\Free_n)\bigr),
  \qquad
  \eta\colon d_1\circ\widetilde\Phi\xrightarrow{\ \simeq\ }\Phi_X,
\]
is contractible.
For every such pair and every $(E,a)\in\Mol(D)$, use $\eta$ to write $\widetilde\Phi(E,a)$ as a diagram $X\xactto[s]F\xinertto[m]\const_E$ in $\Fun(J,\Free_n)$ with $m\circ s\simeq a\circ g$.
Then:
\begin{enumerate}[label=\textup{(\roman*)}]
  \item\ilb{item:mola-restriction-functorial-inert-factorization-diagram} $F\colon J\to\Free_n$ factors through $(\Free_n)^{\Inert}$, and for every $j\in J$ the component $(F_j,s_j)$ is equivalent to $g_j^!(E,a)\in\Mol(X_j)$;
  \item\ilb{item:mola-restriction-functorial-cartesian-section-molecular-occurrences} projecting along $d_2\colon\Fun'([2],\Free_n)\to\cA_n$ sends $(E,a)$ to a cartesian section of $J\times_{\Free_n}\cA_n\to J$ (\lk{lemma.3.1.3}{Lemma\nobreakspace 3.1.3\null }), and the resulting functor
  \[
    d_2\circ\widetilde\Phi\colon\Mol(D)\longrightarrow\Sect^{\mathrm{cart}}_J(J\times_{\Free_n}\cA_n)\simeq\lim_{j\in J^{\op}}\Mol(X_j)
  \]
  is equivalent to the restriction functor induced by the cocone $g$ (\lk{definition.3.1.4}{Definition\nobreakspace 3.1.4\null });
  \item\ilb{item:mola-restriction-functorial-diagram-inert-maps-support} projecting along $d_0\colon\Fun'([2],\Free_n)\to\Fun([1],\Free_n)^{\Inert}$ sends $(E,a)$ to a diagram $J\to(\Free_n)^{\Inert}_{/E}$ with values $(F_j,m_j\colon F_j\inertto E)$.
\end{enumerate}
\end{lemma}
\begin{proof}[prf:mola-restriction-functorial]
\emph{Step~1: the space of pairs is contractible.}
By \lk{section*.88}{Proposition\nobreakspace 1.2.15\null \nobreakspace\textup{{\textup  {(vi)}}\null }} and \lk{corollary.2.6.8}{Corollary\nobreakspace 2.6.8\null }, $d_1\colon\Fun'([2],\Free_n)\xrightarrow{\simeq}\Fun([1],\Free_n)$ is an equivalence.
Hence postcomposition with $d_1$ is an equivalence from the space of functors $\Mol(D)\to\Fun(J,\Fun'([2],\Free_n))$ to the space of functors $\Mol(D)\to\Fun(J,\Fun([1],\Free_n))$.
Its fibre over $\Phi_X$, which is the space of pairs $(\widetilde\Phi,\eta)$, is therefore contractible.
It suffices to prove~\lk{section*.255}{\textup{{\textup  {(i)}}\null }}--\lk{section*.257}{\textup{{\textup  {(iii)}}\null }} for one pair.

\emph{Step~2: factorization over the cone $J^{\triangleright}$.}
Since $(D,\id_D)$ is terminal in $(\Free_n)_{/D}$, the diagram $X$ extends to $\overline X\colon J^{\triangleright}\to(\Free_n)_{/D}$ with $\overline X_\infty=(D,\id_D)$.
Let $\overline g\colon\overline X\Rightarrow\const_D$ be its cocone, so that $\overline g_\infty=\id_D$ and $\Phi_{\overline X}$ restricts to $\Phi_X$ on $J$.
Step~1 for $\overline X$ gives a factorization
\[
  \overline X\xactto[\overline s]\overline F\xinertto[\overline m]\const_E,
  \qquad
  \overline m\circ\overline s\simeq a\circ\overline g,
\]
functorial in $(E,a)\in\Mol(D)$.
Its restriction to $J$ is a pair $(\widetilde\Phi,\eta)$ for $X$.
For every $k\in J^{\triangleright}$, the factorization $\overline X_k\xactto[\overline s_k]\overline F_k\xinertto[\overline m_k]E$ of $a\circ\overline g_k$ gives $(\overline F_k,\overline s_k)\simeq\overline g_k^!(E,a)$ (\lk{lemma.3.1.5}{Lemma\nobreakspace 3.1.5\null }).
For every arrow $\alpha\colon k\to k'$ in $J^{\triangleright}$, we have $\overline m_{k'}\circ\overline F(\alpha)\simeq\overline m_k$ with $\overline m_k,\overline m_{k'}\in\Inert$, so $\overline F(\alpha)\in\Inert$ by right cancellation (\lk{section*.86}{Proposition\nobreakspace 1.2.15\null \nobreakspace\textup{{\textup  {(iv)}}\null }}).
This proves~\lk{section*.255}{\textup{{\textup  {(i)}}\null }}.
Since $\overline m$ has constant target $E$, it restricts to a diagram $J\to(\Free_n)^{\Inert}_{/E}$ (\cite[{Theorem~4.6.4.19, \href{https://kerodon.net/tag/01KU}{Tag\nobreakspace 01KU}}]{Lur18}), which proves~\lk{section*.257}{\textup{{\textup  {(iii)}}\null }}.

\emph{Step~3: the cartesian sections compute restriction.}
Work in the shifted universe pair of \lk{definition.3.1.4}{Definition\nobreakspace 3.1.4\null }.
For every arrow $\alpha$ of $J^{\triangleright}$, the square $(\overline X(\alpha),\overline F(\alpha))$ in $\cA_n$ has inert right leg and is therefore $\ev_0$-cartesian (\lk{lemma.3.1.3}{Lemma\nobreakspace 3.1.3\null }).
Hence $\overline s$ defines a functor
\[
  T\colon\Mol(D)\longrightarrow\Sect^{\mathrm{cart}}_{J^{\triangleright}}\bigl(J^{\triangleright}\times_{\Free_n}\cA_n\bigr),
  \qquad (E,a)\longmapsto(\overline F,\overline s),
\]
whose restriction to $J$ is $d_2\circ\widetilde\Phi$.
At the cone point, the equivalence $\overline m_\infty\circ\overline s_\infty\simeq a\circ\id_D\simeq a$ exhibits $\overline m_\infty$ as a natural transformation $\ev_\infty\circ T\Rightarrow\id_{\Mol(D)}$.
Its components are inert, and they are active by left cancellation because $\overline s_\infty$ and $a$ are active.
Hence they are equivalences (\lk{proposition.1.2.15}{Proposition\nobreakspace 1.2.15\null }\lk{section*.86}{\textup{{\textup  {(iv)}}\null }}, \lk{section*.87}{\textup{{\textup  {(v)}}\null }}), and $\ev_\infty\circ T\simeq\id_{\Mol(D)}$.

By \cite[{Proposition~8.6.8.13, \href{https://kerodon.net/tag/05WP}{Tag\nobreakspace 05WP}}]{Lur18}, cartesian sections over $J^{\triangleright}$ and over $J$ compute the limits of $k\mapsto\Mol(\overline X_k)$ over $(J^{\triangleright})^{\op}$ and of $j\mapsto\Mol(X_j)$ over $J^{\op}$, and restriction of sections to $J$ computes the comparison map between them.
Since $\infty$ is initial in $(J^{\triangleright})^{\op}$, the evaluation $\ev_\infty$ is an equivalence onto $\Mol(D)$, and its inverse followed by restriction to $J$ is the functor $\Mol(D)\to\lim_{j\in J^{\op}}\Mol(X_j)$ induced by $g$.
This inverse is $T$, so $d_2\circ\widetilde\Phi$ is the functor induced by $g$.
This proves~\lk{section*.256}{\textup{{\textup  {(ii)}}\null }}.
\end{proof}

\begin{lemma}[Change of dimension for molecules]
\label{lem:mola-dimension-change}
Let $0\leq m\leq n$.
The inclusion $\cA_m\hookrightarrow\cA_n\times_{\Free_n}\Free_m$ of cartesian fibrations over $\Free_m$ (\lk{notation.3.1.2}{Notation\nobreakspace 3.1.2\null }, \lk{lemma.3.1.3}{Lemma\nobreakspace 3.1.3\null }) is an equivalence, inducing for every $D\in\Free_m$ an equivalence $(\Free_m)^{\Act}_{D/}\xrightarrow{\simeq}(\Free_n)^{\Act}_{D/}$ natural in $D\in\Free_m^{\op}$.
In particular, $\Mol(D)$ is independent of the ambient dimension $n\geq m$, so $\Mol_i=\Mol(c_i)$ for $0\leq i\leq n$ and $\partial\Mol_i=\Mol(\partial c_i)$ for $0\leq i\leq n+1$.
\end{lemma}
\begin{proof}[prf:mola-dimension-change]
By \lk{corollary.2.6.9}{Corollary\nobreakspace 2.6.9\null } and \lk{section*.97}{Lemma\nobreakspace 1.2.18\null \nobreakspace\textup{{\textup  {(i)}}\null }}, $\Free_m\hookrightarrow\Free_n$ is full and preserves and reflects active functors.
Thus $\cA_m\hookrightarrow\cA_n\times_{\Free_n}\Free_m$ is fully faithful.
For every $D\in\Free_m$ and every active $a\colon D\to E$ in $\Free_n$, $(E,a,\id_E)$ supports $a$, so \lk{corollary.2.6.10}{Corollary\nobreakspace 2.6.10\null } gives $E\simeq\Supp(a_{\leq m})\in\Free_m$.
This gives essential surjectivity, hence an equivalence over $\Free_m$.
An equivalence of $\infty$-categories over $\Free_m$ preserves and reflects cartesian morphisms \cite[{Proposition~5.1.2.1, \href{https://kerodon.net/tag/01TL}{Tag\nobreakspace 01TL}}]{Lur18}.
Hence the induced equivalences on fibres commute with the restriction functors $g^!$ (\lk{definition.3.1.4}{Definition\nobreakspace 3.1.4\null }).
The final assertions follow from \lk{lemma.2.1.9}{Lemma\nobreakspace 2.1.9\null }, since $c_i\in\Free_i$ and $\partial c_i\in\Free_{\max(i-1,0)}$.
\end{proof}

\begin{definition}[Signed faces and boundary profiles]
\label{def:mola-faces}
Using \lk{definition.3.1.4}{Definition\nobreakspace 3.1.4\null }, \lk{lemma.3.1.5}{Lemma\nobreakspace 3.1.5\null }, and \lk{lemma.3.1.9}{Lemma\nobreakspace 3.1.9\null }, for $0\leq i<n$ and $\epsilon\in\{-,+\}$ define the \emph{signed face functor}
\[
  \partial_i^\epsilon=(\sigma_i^\epsilon)^!\colon\Mol_n\longrightarrow\Mol_i,
  \qquad (P,p)\longmapsto\bigl(\Supp(p\sigma_i^\epsilon),s_{p\sigma_i^\epsilon}\bigr),
\]
and for $n\geq0$ define the \emph{boundary profile functor}
\[
  \partial=(\partial c_n\to c_n)^!\colon\Mol_n\longrightarrow\partial\Mol_n,
  \qquad (P,p)\longmapsto\bigl(\Supp(p|_{\partial c_n}),s_{p|_{\partial c_n}}\bigr).
\]
Restricting $\Mol$ along $\Face_n^{\op}\to\Free_n^{\op}$, $(i,\epsilon)\mapsto c_i$ (\lk{notation.1.1.26}{Notation\nobreakspace 1.1.26\null }, \lk{lemma.2.1.9}{Lemma\nobreakspace 2.1.9\null }), yields a diagram $\Face_n^{\op}\to\widehat{\Cat}_\infty$ with values $\Mol_i$ and transition functors $\partial_i^\epsilon$.
\end{definition}

\begin{lemma}[Supports are functorial over a fixed target]
\label{lem:mola-support-reflection}
Let $n\geq0$, let $C\in\Catn{n}$, and let $\im_C\colon(\Catn{n})_{/C}\to(\Catn{n})^{\Inert}_{/C}$ be the left adjoint of \lk{lemma.1.3.3}{Lemma\nobreakspace 1.3.3\null } and \lk{notation.1.3.4}{Notation\nobreakspace 1.3.4\null } sending $(X,x)$ to $(\Supp(x),j_x)$ with unit $s_x$ (\lk{definition.1.3.1}{Definition\nobreakspace 1.3.1\null }).
For every morphism $\sigma\colon(X',y)\to(X,x)$ in $(\Catn{n})_{/C}$, the morphism $\im_C(\sigma)\colon\Supp(y)\to\Supp(x)$ is inert, and $(\Supp(y),s_y,\im_C(\sigma))$ is a support of $s_x\circ\sigma\colon X'\to\Supp(x)$.
\end{lemma}
\begin{proof}[prf:mola-support-reflection]
Apply \lk{lemma.1.3.3}{Lemma\nobreakspace 1.3.3\null } and \lk{notation.1.3.4}{Notation\nobreakspace 1.3.4\null } to the factorization system of \lk{proposition.1.2.15}{Proposition\nobreakspace 1.2.15\null } with target $C$.
The morphism $\im_C(\sigma)$ lies in $((\Catn{n})^{\Inert})_{/C}$ and hence is inert.
Naturality of the unit gives $s_x\circ\sigma\simeq\im_C(\sigma)\circ s_y$, the required active--inert factorization.
\end{proof}

\begin{lemma}[Gluing supports in free categories]
\label{lem:mola-support-gluing}
Let $X\in\Cpd_n$ and $C=\Free X\in\Free_n$.
Let $I$ be a small $\infty$-category and let $Y\colon I\to(\Catn{n})_{/C}$, $i\mapsto(Y_i,f_i)$, be a diagram with colimit $(Y_\infty,f)$.
Let $(G,g)=\colim_{i\in I}(\Supp(f_i),j_{f_i})$ in $(\Catn{n})_{/C}$.
Then $(G,g)$ is the image under $\Free_{/X}\colon(\Cpd_n)_{/X}\xrightarrow{\simeq}(\Catn{n})^{\Inert}_{/C}$ of a colimit in $(\Cpd_n)_{/X}$; in particular $G\in\Free_n$ and $g\in\Inert$.
The induced functor $a\colon Y_\infty\to G$ is active, so $(G,a,g)$ is a support of $f$, and
\[
  \Supp\Bigl(\colim_{i\in I}f_i\Bigr)\simeq\colim_{i\in I}\Supp(f_i).
\]
Supports of identities, composites, and spheres are computed as follows.
\begin{enumerate}[label=\textup{(\roman*)}]
  \item\ilb{item:mola-support-gluing-identities} \emph{Identities.}
  For $1\leq k\leq n$ and $x\in\Map(c_{k-1},C)$, $(\Supp(x),s_x\circ\walkingid,j_x)$ is a support of $1_x=x\circ\walkingid$.
  \item\ilb{item:mola-support-gluing-composites} \emph{Composites.}
  For $0\leq i<k\leq n$ and a composable pair $(x_1,x_2,\theta)$ of $k$-cells of $C$ in direction $i$ (\lk{definition.1.1.22}{Definition\nobreakspace 1.1.22\null }), with $w=x_1\sigma_i^+$ and $\theta\colon w\simeq x_2\sigma_i^-$, the pushout
  \[
    \bigl(\Supp(x_1)\mathop{\amalg}_{\Supp(w)}\Supp(x_2),\ (s_{x_1}\amalg_{s_w}s_{x_2})\circ\nabla_{i,k},\ (j_{x_1},j_{x_2})\bigr)
  \]
  along the inert restriction maps $\Supp(w)\inertto\Supp(x_1)$ and $\Supp(w)\inertto\Supp(x_2)$ is a support of $x_2\circ_ix_1$, and its inert map $(j_{x_1},j_{x_2})$ to $C$ is the image under $\Free_{/X}$ of a pushout in $(\Cpd_n)_{/X}$.
  \item\ilb{item:mola-support-gluing-spheres} \emph{Spheres.}
  For $1\leq k\leq n+1$ and $\beta\colon\partial c_k=c_{k-1}\amalg_{\partial c_{k-1}}c_{k-1}\to C$ with restrictions $x^-,x^+\colon c_{k-1}\to C$ and $\beta'\colon\partial c_{k-1}\to C$, the pushout
  \[
    \bigl(\Supp(x^-)\mathop{\amalg}_{\Supp(\beta')}\Supp(x^+),\ s_{x^-}\amalg_{s_{\beta'}}s_{x^+},\ (j_{x^-},j_{x^+})\bigr)
  \]
  along the support restriction maps is a support of $\beta$, and its inert map $(j_{x^-},j_{x^+})$ to $C$ is the image under $\Free_{/X}$ of a pushout in $(\Cpd_n)_{/X}$.
\end{enumerate}
\end{lemma}
\begin{proof}[prf:mola-support-gluing]
As a left adjoint (\lk{lemma.1.3.3}{Lemma\nobreakspace 1.3.3\null }, \lk{notation.1.3.4}{Notation\nobreakspace 1.3.4\null }, \lk{lemma.3.1.11}{Lemma\nobreakspace 3.1.11\null }), $\im_C$ preserves small colimits \cite[{Corollary~7.1.4.28, \href{https://kerodon.net/tag/02KE}{Tag\nobreakspace 02KE}}]{Lur18}.
By \lk{corollary.2.6.12}{Corollary\nobreakspace 2.6.12\null }, $\Free_{/X}$ is an equivalence $(\Cpd_n)_{/X}\xrightarrow{\simeq}(\Catn{n})^{\Inert}_{/C}$.
Since $\Free$ preserves small colimits (\lk{lemma.2.1.7}{Lemma\nobreakspace 2.1.7\null }) and slice projections preserve and detect small colimits (\cite[{Proposition~7.1.4.26, \href{https://kerodon.net/tag/02KB}{Tag\nobreakspace 02KB}}]{Lur18}, \cite[{Corollary~7.1.4.27, \href{https://kerodon.net/tag/02KC}{Tag\nobreakspace 02KC}}]{Lur18}), the inclusion $(\Catn{n})^{\Inert}_{/C}\hookrightarrow(\Catn{n})_{/C}$ preserves small colimits and identifies them via $\Free_{/X}$ with colimits in $(\Cpd_n)_{/X}$ (\lk{corollary.2.6.12}{Corollary\nobreakspace 2.6.12\null }, \lk{corollary.2.6.18}{Corollary\nobreakspace 2.6.18\null }).
Hence $(G,g)\simeq\im_C(Y_\infty,f)$ has $G\in\Free_n$ and $g\in\Inert$, while $a\colon Y_\infty\to G$ is a colimit of active arrows $s_{f_i}$ in $\Fun([1],\Catn{n})$, hence active (\lk{section*.83}{Proposition\nobreakspace 1.2.15\null \nobreakspace\textup{{\textup  {(i)}}\null }}, \cite[{Proposition~7.1.8.2, \href{https://kerodon.net/tag/05QG}{Tag\nobreakspace 05QG}}]{Lur18}).

Clause~\lk{section*.261}{\textup{{\textup  {(i)}}\null }} is \lk{section*.101}{Lemma\nobreakspace 1.3.5\null \nobreakspace\textup{{\textup  {(i)}}\null }} for $\walkingid\in\Act$ (\lk{section*.91}{Corollary\nobreakspace 1.2.16\null \nobreakspace\textup{{\textup  {(ii)}}\null }}).
Clause~\lk{section*.262}{\textup{{\textup  {(ii)}}\null }} applies the colimit formula to the span $(c_k,x_1)\leftarrow(c_i,w)\to(c_k,x_2)$, whose second leg lies over $C$ by $\theta$ (\lk{section*.50}{Proposition\nobreakspace 1.1.21\null \nobreakspace\textup{{\textup  {(i)}}\null }}, \cite[{Proposition~7.1.4.26, \href{https://kerodon.net/tag/02KB}{Tag\nobreakspace 02KB}}]{Lur18}, \cite[{Corollary~7.1.4.27, \href{https://kerodon.net/tag/02KC}{Tag\nobreakspace 02KC}}]{Lur18}), followed by \lk{section*.101}{Lemma\nobreakspace 1.3.5\null \nobreakspace\textup{{\textup  {(i)}}\null }} for $\nabla_{i,k}\in\Act$ (\lk{section*.91}{Corollary\nobreakspace 1.2.16\null \nobreakspace\textup{{\textup  {(ii)}}\null }}).
Clause~\lk{section*.263}{\textup{{\textup  {(iii)}}\null }} applies the colimit formula to $(c_{k-1},x^-)\leftarrow(\partial c_{k-1},\beta')\to(c_{k-1},x^+)$ (\lk{notation.1.1.26}{Notation\nobreakspace 1.1.26\null }, \lk{section*.57}{Lemma\nobreakspace 1.1.27\null \nobreakspace\textup{{\textup  {(i)}}\null }}).
\end{proof}

\begin{notation}[Structure functors and labellings]
\label{not:mola-labellings}
For $C\in\Free_n$, the \emph{structure functor} of $C$ is $\operatorname{str}_C=\Free(!_{\Gen(C)})\colon C\to\Univ{n}$; it is inert (\lk{notation.2.6.4}{Notation\nobreakspace 2.6.4\null }, \lk{definition.2.7.4}{Definition\nobreakspace 2.7.4\null }, \lk{corollary.2.7.6}{Corollary\nobreakspace 2.7.6\null }).
For $X\in\Cpd_n$ and $E\in\Free_n$, write $X(E)=\Map_{\Cpd_n}(\Gen(E),X)$ for the space of \emph{labellings} of $E$ in $X$.
\end{notation}

\begin{notation}[Factorization spaces]
\label{not:mola-factorization-spaces}
Let $n\geq0$ and let $D,Z\in\Free_n$.
Write
\[
  \Fact_{\Free_n}(D,Z)=\Mol(D)\mathop{\times}_{\Free_n}(\Free_n)^{\Inert}_{/Z}.
\]
\end{notation}

\begin{lemma}[Factorizations through free categories form the mapping space]
\label{lem:mola-free-factorizations}
Let $n\geq0$ and let $D,Z\in\Free_n$.
The $\infty$-category $\Fact_{\Free_n}(D,Z)$ (\lk{notation.3.1.14}{Notation\nobreakspace 3.1.14\null }) is an $\infty$-groupoid, composition $(E,a,m)\mapsto m\circ a$ is an equivalence
\[
  \Fact_{\Free_n}(D,Z)\xrightarrow{\ \simeq\ }\Map(D,Z),
\]
and the fibre of the first projection $\Fact_{\Free_n}(D,Z)\to\Mol(D)^{\simeq}$ over $(E,a)$ is the union of inert components $\Map^{\Inert}(E,Z)\subseteq\Map(E,Z)$.
\end{lemma}
\begin{proof}[prf:mola-free-factorizations]
By \lk{section*.88}{Proposition\nobreakspace 1.2.15\null \nobreakspace\textup{{\textup  {(vi)}}\null }}, \lk{corollary.2.6.8}{Corollary\nobreakspace 2.6.8\null }, \lk{notation.3.1.2}{Notation\nobreakspace 3.1.2\null }, and \cite[{Theorem~1.5.6.1, \href{https://kerodon.net/tag/0079}{Tag\nobreakspace 0079}}]{Lur18}, both maps
\begin{equations*}[rL]
  d_1\colon\Fun'([2],\Free_n)&\xrightarrow{\ \simeq\ }\Fun([1],\Free_n),\\
  \Fun([2],\Free_n)&\xrightarrow{\ \simeq\ }\Fun([1],\Free_n)\mathop{\times}_{\Free_n}\Fun([1],\Free_n)
    \qquad\text{(spine restriction)}
\end{equations*}
are equivalences over $\Free_n\times\Free_n$ (via $(\ev_0,\ev_2)$ and $(\ev_0,\ev_1)$).
Taking endpoint fibres over $(D,Z)$ identifies $\Fact_{\Free_n}(D,Z)$ with $\Map(D,Z)$ via $(E,a,m)\mapsto m\circ a$ \cite[{Theorem~4.6.4.19, \href{https://kerodon.net/tag/01KU}{Tag\nobreakspace 01KU}}]{Lur18}, so $\Fact_{\Free_n}(D,Z)$ is an $\infty$-groupoid.
Applying the pullback-preserving right adjoint $(-)^{\simeq}$ (\cite[{Corollary~4.4.3.11, \href{https://kerodon.net/tag/01H1}{Tag\nobreakspace 01H1}}]{Lur18}, \cite[{Proposition~4.4.3.17, \href{https://kerodon.net/tag/01D8}{Tag\nobreakspace 01D8}}]{Lur18}, \cite[{Proposition~4.4.3.23, \href{https://kerodon.net/tag/01DA}{Tag\nobreakspace 01DA}}]{Lur18}, \cite[{Corollary~7.1.4.28, \href{https://kerodon.net/tag/02KE}{Tag\nobreakspace 02KE}}]{Lur18}) to
\[
  \Fact_{\Free_n}(D,Z)\mathop{\times}_{\Mol(D)}\{(E,a)\}
  \simeq(\Free_n)^{\Inert}_{/Z}\mathop{\times}_{\Free_n}\{E\}
  \simeq\Map^{\Inert}(E,Z)
\]
identifies the fibre of $\Fact_{\Free_n}(D,Z)\to\Mol(D)^{\simeq}$ over $(E,a)$ with $\Map^{\Inert}(E,Z)$.
\end{proof}

\begin{proposition}[Molecules under $D$ are maps to $\Univ{n}$]
\label{prop:mola-molecules-classified}
Let $n\geq0$ and $D\in\Free_n$.
Taking $Z=\Univ{n}$ in \lk{lemma.3.1.15}{Lemma\nobreakspace 3.1.15\null } gives an equivalence of spaces (\lk{notation.3.1.13}{Notation\nobreakspace 3.1.13\null })
\[
  \Mol(D)^{\simeq}\xrightarrow{\ \simeq\ }\Map(D,\Univ{n}),
  \qquad (E,a)\longmapsto\operatorname{str}_E\circ a,
\]
with inverse $f\mapsto(\Supp(f),s_f)$.
\end{proposition}
\begin{proof}[prf:mola-molecules-classified]
Take $Z=\Univ{n}$ in \lk{lemma.3.1.15}{Lemma\nobreakspace 3.1.15\null }.
Each fibre $\Map^{\Inert}(E,\Univ{n})$ is contractible at $\operatorname{str}_E$ (\lk{corollary.2.7.6}{Corollary\nobreakspace 2.7.6\null }, \lk{theorem.2.6.2}{Theorem\nobreakspace 2.6.2\null }), so $\Fact_{\Free_n}(D,\Univ{n})\to\Mol(D)^{\simeq}$ is an equivalence \cite[{Corollary~5.1.6.4, \href{https://kerodon.net/tag/01VE}{Tag\nobreakspace 01VE}}]{Lur18} with inverse $(E,a)\mapsto(E,a,\operatorname{str}_E)$, yielding $\Mol(D)^{\simeq}\xrightarrow{\simeq}\Map(D,\Univ{n})$ with inverse $f\mapsto(\Supp(f),s_f)$.
\end{proof}

\begin{corollary}[Molecule categories are essentially small]
\label{cor:mola-molecules-small}
Let $n\geq0$ and $D\in\Free_n$.
The $\infty$-category $\Mol(D)$ is essentially small, the functor $\Mol$ of \lk{definition.3.1.4}{Definition\nobreakspace 3.1.4\null } factors through $\CatInf\hookrightarrow\widehat{\Cat}_\infty$, and $\Mol(D)_k\in\Spa$ for every $k\geq0$.
\end{corollary}
\begin{proof}[prf:mola-molecules-small]
Since $\Mol(D)^{\simeq}\simeq\Map(D,\Univ{n})\in\Spa$ (\lk{proposition.3.1.16}{Proposition\nobreakspace 3.1.16\null }) and $\Mol(D)$ is locally small (\lk{convention.1.1.7}{Convention\nobreakspace 1.1.7\null }, \cite[{Proposition~9.4.7.2, \href{https://kerodon.net/tag/06K7}{Tag\nobreakspace 06K7}}]{Lur18}, \cite[{Remark~9.4.7.14, \href{https://kerodon.net/tag/06KK}{Tag\nobreakspace 06KK}}]{Lur18}, \cite[{Corollary~4.6.8.18, \href{https://kerodon.net/tag/02R3}{Tag\nobreakspace 02R3}}]{Lur18}), $\Mol(D)$ is essentially small \cite[{Proposition~4.9.7.7, \href{https://kerodon.net/tag/03TW}{Tag\nobreakspace 03TW}}]{Lur18}.
Passing to an equivalent small $\infty$-category (\cite[{Variant~4.9.5.6, \href{https://kerodon.net/tag/03SM}{Tag\nobreakspace 03SM}}]{Lur18}, \cite[{Proposition~4.9.7.7, \href{https://kerodon.net/tag/03TW}{Tag\nobreakspace 03TW}}]{Lur18}) gives $\Mol(D)_k\in\Spa$ and factors $\Mol$ through $\CatInf$.
\end{proof}

\begin{lemma}[Molecules of spaces are trivial]
\label{lem:mola-dimension-zero}
Let $D\in\Free_0=\Spa$.
Then $\Mol(D)$ is a contractible $\infty$-groupoid whose objects are the equivalences $D\xrightarrow{\simeq}E$ in $\Spa$.
In particular, $\Mol_0\simeq\ast$ and $\partial\Mol_0\simeq\ast$.
\end{lemma}
\begin{proof}[prf:mola-dimension-zero]
For $n=0$, $\Free_0=\Spa$ (\lk{definition.2.1.2}{Definition\nobreakspace 2.1.2\null }) and every morphism of $\Spa$ is inert (\lk{section*.95}{Lemma\nobreakspace 1.2.17\null \nobreakspace\textup{{\textup  {(iii)}}\null }}), so $a\colon D\to E$ is active if and only if it is an equivalence (\lk{section*.87}{Proposition\nobreakspace 1.2.15\null \nobreakspace\textup{{\textup  {(v)}}\null }}).
Let $(S,b)\in\Spa_{D/}$.
If $a$ is an equivalence, then $\Map_{D/}((E,a),(S,b))\simeq\fib_b(a^*\colon\Map(E,S)\to\Map(D,S))$ is contractible \cite[{Corollary~4.6.8.18, \href{https://kerodon.net/tag/02R3}{Tag\nobreakspace 02R3}}]{Lur18}.
Hence $\Mol(D)\hookrightarrow\Spa_{D/}$ is the full subcategory of initial objects; it contains $(D,\id_D)$, so it is a contractible $\infty$-groupoid (\cite[{Corollary~4.7.3.14, \href{https://kerodon.net/tag/02HM}{Tag\nobreakspace 02HM}}]{Lur18}).
Taking $D=c_0$ and $D=\partial c_0=\varnothing$ gives $\Mol_0\simeq\ast$ and $\partial\Mol_0\simeq\ast$.
\end{proof}

\begin{proposition}[Cells are labelled molecules]
\label{prop:mola-cells-labelled}
Let $r\geq0$ and let $D\in\Free_r$.
\begin{enumerate}[label=\textup{(\roman*)}]
  \item\ilb{item:mola-cells-labelled-mapping-spaces-colimits-molecular-labelings}
    As $X$ varies in $\Cpd_r$, the factorization equivalence and first projection of \lk{lemma.3.1.15}{Lemma\nobreakspace 3.1.15\null } assemble into a natural transformation
    \[
      \varpi_{D,X}\colon\Map(D,\Free X)\xleftarrow{\ \simeq\ }\Fact_{\Free_r}(D,\Free X)\longrightarrow\Mol(D)^{\simeq}
    \]
    in $\Fun(\Cpd_r,\Spa)$ sending $f\colon D\to\Free X$ to its marked active support $(\Supp(f),s_f)$.
    For every $(D\xactto[a]E)\in\Mol(D)^{\simeq}$, the map $h\mapsto\Free(h)\circ a$ defines an equivalence
    \[
      X(E)=\Map_{\Cpd_r}\bigl(\Gen(E),X\bigr)\xrightarrow{\ \simeq\ }\fib_{(D\actto E)}\bigl(\varpi_{D,X}\bigr),
    \]
    natural in $((D\actto E),X)\in(\Mol(D)^{\simeq})^{\op}\times\Cpd_r$.
    Consequently, $\Map(D,\Free X)\simeq\colim_{(D\actto E)\in\Mol(D)^{\simeq}}X(E)$ naturally in $X\in\Cpd_r$.
  \item\ilb{item:mola-cells-labelled-homotopy-orbit-formula-labeled} For $D=c_n$ and $X\in\Cpd_n$,
  \[
    \Map(c_n,\Free X)\simeq\coprod_{[P]\in\pi_0\Mol_n^{\simeq}}X(P)_{h\Aut_{\Mol_n}(P)}.
  \]
  \item\ilb{item:mola-cells-labelled-boundary-family}
    For every $k\geq1$, $\partial c_k$ belongs to $\Free_{k-1}$ and the active undercategory $\Mol(\partial c_k)$ computed in $\Free_{k-1}$ coincides with $\partial\Mol_k$.
    Writing $\mathscr B_k:=(\partial\Mol_k)^{\simeq}$, $e_k\colon\mathscr B_k\to\Cpd_{k-1}$ for $b=(\partial c_k\xactto[\beta_b]B_b)\mapsto\Gen(B_b)$, and $R_k(C):=\Map(\partial c_k,\Free C)$ ($C\in\Cpd_{k-1}$), there is a natural projection $\varpi_C\colon R_k(C)\to\mathscr B_k$ in $\Fun(\Cpd_{k-1},\Spa)$ with natural fibre equivalences
    \[
      \Map_{\Cpd_{k-1}}\bigl(e_k(b),C\bigr)\xrightarrow{\ \simeq\ }\fib_b\bigl(\varpi_C\colon R_k(C)\to\mathscr B_k\bigr),
      \qquad
      h\longmapsto\Free(h)\circ\beta_b,
    \]
    in $(b,C)\in\mathscr B_k^{\op}\times\Cpd_{k-1}$.
\end{enumerate}
\end{proposition}
\begin{proof}[prf:mola-cells-labelled]
\emph{Assertion~\lk{section*.269}{\textup{{\textup  {(i)}}\null }}.}
By \lk{theorem.2.6.2}{Theorem\nobreakspace 2.6.2\null }, $\Free\colon\Cpd_r\xrightarrow{\simeq}(\Free_r)^{\Inert}$ is an equivalence.
As in \lk{section*.265}{Proof of\space Lemma\nobreakspace 3.1.15\null }, pulling back the factorization equivalence $d_1\colon\Fun'([2],\Free_r)\xrightarrow{\simeq}\Fun([1],\Free_r)$ over $\Free_r\times\Free_r$ (\lk{lemma.3.1.15}{Lemma\nobreakspace 3.1.15\null }, \lk{notation.3.1.14}{Notation\nobreakspace 3.1.14\null }) along $\{D\}\times(\Free_r)^{\Inert}\to\Free_r\times\Free_r$ yields an equivalence of left fibrations over $(\Free_r)^{\Inert}\simeq\Cpd_r$ whose fibre over $X\in\Cpd_r$ is the composition equivalence $\Fact_{\Free_r}(D,\Free X)\xrightarrow{\simeq}\Map(D,\Free X)$.
For a morphism of factorizations over $(\id_D,r)$ with $r$ inert, let $u$ be the middle map. The relation $ua\simeq a'$ for active $a,a'$ makes $u$ active by left cancellation. The relation $m'u\simeq rm$ for inert $m',r,m$ makes $u$ inert by right cancellation (\lk{section*.86}{Proposition\nobreakspace 1.2.15\null \nobreakspace\textup{{\textup  {(iv)}}\null }}).
Thus $u$ is an equivalence and restricting $\ev_{01}$ to this pullback lands in the core $\Mol(D)^{\simeq}$ (giving the core pullback $\Fact_{\Free_r}(D,\Free X)\simeq\Mol(D)^{\simeq}\times_{\Free_r^{\simeq}}((\Free_r)^{\Inert}_{/\Free X})^{\simeq}$ of \lk{lemma.3.1.15}{Lemma\nobreakspace 3.1.15\null }) and straightens to the natural transformation $\varpi_{D,-}\colon\Map(D,\Free(-))\Rightarrow\const(\Mol(D)^{\simeq})$ in $\Fun(\Cpd_r,\Spa)$.
Restricting the Yoneda right fibration $(\Free_r)^{\Inert}_{/\Free X}\to(\Free_r)^{\Inert}$ to $\Free_r^{\simeq}$ and pulling back along $\Mol(D)^{\simeq}\to\Free_r^{\simeq}$ straightens canonically to $((D\xactto[a]E),X)\mapsto\Map^{\Inert}(E,\Free X)$.
Under $\Free\Gen(E)\simeq E$, the map $h\mapsto\Free(h)$ is an equivalence $X(E)=\Map_{\Cpd_r}(\Gen(E),X)\xrightarrow{\simeq}\Map^{\Inert}(E,\Free X)$.
The factorization $(E,a,\Free(h))$ represents the point $\Free(h)\circ a$ of $\fib_{(D\actto E)}(\varpi_{D,X})$, so $h\mapsto\Free(h)\circ a$ is the asserted equivalence, natural in $((D\actto E),X)\in(\Mol(D)^{\simeq})^{\op}\times\Cpd_r$.
Finally, since $\Mol(D)^{\simeq}$ is an $\infty$-groupoid, inversion identifies $\Mol(D)^{\simeq}\simeq(\Mol(D)^{\simeq})^{\op}$, and under straightening $\Spa_{/\Mol(D)^{\simeq}}\simeq\PSh(\Mol(D)^{\simeq})$ (\lk{proposition.A.1.2}{Proposition\nobreakspace A.1.2\null }) the forgetful left adjoint $\mathrm{dom}\dashv(-)\times\Mol(D)^{\simeq}$ corresponds to $\colim\dashv\const$, giving $\Map(D,\Free X)\simeq\colim_{(D\actto E)\in\Mol(D)^{\simeq}}X(E)$ naturally in $X\in\Cpd_r$ (\cite[{Corollary~4.4.3.8, \href{https://kerodon.net/tag/01NV}{Tag\nobreakspace 01NV}}]{Lur18}, \cite[{Proposition~7.4.3.1, \href{https://kerodon.net/tag/02VE}{Tag\nobreakspace 02VE}}]{Lur18}).

\emph{Assertion~\lk{section*.270}{\textup{{\textup  {(ii)}}\null }}.}
Choosing one representative $P$ in each component $[P]\in\pi_0\Mol_n^{\simeq}$ decomposes the essentially small $\infty$-groupoid $\Mol_n^{\simeq}$ (\lk{corollary.3.1.17}{Corollary\nobreakspace 3.1.17\null }) as $\coprod_{[P]\in\pi_0\Mol_n^{\simeq}}B\Aut_{\Mol_n}(P)$; evaluating~\lk{section*.269}{\textup{{\textup  {(i)}}\null }} at $r=n$ and $D=c_n$ splits the colimit into homotopy orbits $X(P)_{h\Aut_{\Mol_n}(P)}$.

\emph{Assertion~\lk{section*.271}{\textup{{\textup  {(iii)}}\null }}.}
By \lk{lemma.2.1.9}{Lemma\nobreakspace 2.1.9\null }, $\partial c_k\in\Free_{k-1}$.
By \lk{lemma.3.1.9}{Lemma\nobreakspace 3.1.9\null }, the active undercategory $\Mol(\partial c_k)=(\Free_{k-1})^{\Act}_{\partial c_k/}$ agrees with $\partial\Mol_k$, so every $B_b$ ($b\in\mathscr B_k$) lies coherently in $\Free_{k-1}$, and $e_k=\Gen|_{\mathscr B_k}\colon\mathscr B_k\to\Cpd_{k-1}$ is well defined on the core $\mathscr B_k$ (equivalences are inert, so $\Gen$ acts on $\mathscr B_k\to\Free_{k-1}^{\simeq}\simeq((\Free_{k-1})^{\Inert})^{\simeq}$).
Applying~\lk{section*.269}{\textup{{\textup  {(i)}}\null }} at $r=k-1$ and $D=\partial c_k$ yields $\varpi_C\colon R_k(C)\to\mathscr B_k$ and the fibre equivalences $h\mapsto\Free(h)\circ\beta_b$.
\end{proof}

\section{Descent, composition, and identity molecules}\label{sec:mola-descent}

\begin{lemma}[Undercategories of molecule categories are molecule categories]
\label{lem:mola-undercategories}
Let $n\geq0$, let $D\in\Free_n$, and let $(E,b)\in\Mol(D)$.
Forgetting $D$ induces equivalences $\Mol(D)_{(E,b)/}\xrightarrow{\simeq}\Mol(E)$ and
\[
  \fib_{(E,b)}\bigl(\ev_0\colon\Fun([1],\Mol(D))^{\simeq}\to\Mol(D)^{\simeq}\bigr)\xrightarrow{\ \simeq\ }\Mol(E)^{\simeq}.
\]
\end{lemma}
\begin{proof}[prf:mola-undercategories]
Forgetting $D$ identifies the iterated slice $((\Free_n)_{D/})_{(E,b)/}$ with $(\Free_n)_{E/}$ by the universal property of slices \cite[{Proposition~4.3.6.13, \href{https://kerodon.net/tag/01C1}{Tag\nobreakspace 01C1}}]{Lur18}.
For every $g\colon E\to Z$ in $\Free_n$, $g\circ b$ is active if and only if $g$ is active (\lk{section*.84}{Proposition\nobreakspace 1.2.15\null \nobreakspace\textup{{\textup  {(ii)}}\null }}, \lk{section*.86}{Proposition\nobreakspace 1.2.15\null \nobreakspace\textup{{\textup  {(iv)}}\null }}).
Thus the equivalence of slices restricts to the full subcategories $\Mol(D)_{(E,b)/}$ and $\Mol(E)$.
Taking maximal subgroupoids identifies $(\Mol(D)_{(E,b)/})^{\simeq}$ with $\fib_{(E,b)}(\ev_0)$ \cite[{Theorem~4.6.4.19, \href{https://kerodon.net/tag/01KU}{Tag\nobreakspace 01KU}}]{Lur18}.
\end{proof}

\begin{lemma}[Active precomposition is a left fibration]
\label{lem:mola-active-precomposition}
Let $n\geq0$ and let $\nu\colon D'\actto D$ be an active functor in $\Free_n$.
Then precomposition $\nu^*=\nu^!\colon\Mol(D)\to\Mol(D')$, $(E,a)\mapsto(E,a\circ\nu)$, is a left fibration of $\infty$-categories: the map
\[
  \Fun([1],\Mol(D))^{\simeq}\longrightarrow\Mol(D)^{\simeq}\mathop{\times}_{\Mol(D')^{\simeq}}\Fun([1],\Mol(D'))^{\simeq},
  \qquad f\longmapsto(\ev_0f,\nu^*f),
\]
is an equivalence of spaces.
For every $(E,b)\in\Mol(D')$, the map from the fibre of $\nu^*\colon\Mol(D)\to\Mol(D')$ over $(E,b)$ to $\fib_b(\nu^*\colon\Map(D,E)\to\Map(D',E))$ induced by forgetting to $\Free_n$ is an equivalence.
Moreover, for every $(E,b)\in\Mol(D)$, the induced undercategory functor $\nu^*_{(E,b)/}=\nu^!_{(E,b)/}$ and the forgetful equivalences $\operatorname{forg}_{(E,b)}$ and $\operatorname{forg}_{(E,b\circ\nu)}$ of \lk{lemma.3.2.1}{Lemma\nobreakspace 3.2.1\null } fit into a commutative triangle
\[
  \dg{51}{194.66083pt}{35.5049pt}{29.88683pt}
\]
so that $\operatorname{forg}_{(E,b\circ\nu)}\circ\nu^*_{(E,b)/}\simeq\operatorname{forg}_{(E,b)}$ and $\nu^*_{(E,b)/}$ is an equivalence.
In particular, the $\ev_0$-fibre equivalences of \lk{lemma.3.2.1}{Lemma\nobreakspace 3.2.1\null } at $(E,b)\in\Mol(D)$ and at $(E,b\circ\nu)\in\Mol(D')$ commute with the equivalence on $\ev_0$-fibres induced by $\nu^*$.
\end{lemma}
\begin{proof}[prf:mola-active-precomposition]
The undercategory projection $(\Free_n)_{D/}\to\Free_n$ is the left fibration represented by $D$ \cite[{Proposition~4.3.6.8, \href{https://kerodon.net/tag/01BZ}{Tag\nobreakspace 01BZ}}]{Lur18}.
Over $\Free_n$, precomposition $\nu^*$ is the morphism of left fibrations classified by the natural transformation $\Map(D,-)\to\Map(D',-)$ (the dual of \lk{proposition.A.1.2}{Proposition\nobreakspace A.1.2\null } in the universe $\mathcal U_1$ of \lk{convention.1.1.1}{Convention\nobreakspace 1.1.1\null }).
Given a point in $(\Free_n)_{D/}$ and an arrow from its image in $(\Free_n)_{D'/}$, project the arrow to $\Free_n$ and take its lift from the given point in $(\Free_n)_{D/}$.
Both represented projections have contractible spaces of such lifts, so this gives the contractible lift in $(\Free_n)_{D/}$ over the original arrow.
The fibre over $(E,b)$ is the fibre of $\Map(D,E)\to\Map(D',E)$ over $b$.
For $(E,a)\in(\Free_n)_{D/}$, $a\circ\nu$ is active if and only if $a$ is active (\lk{section*.84}{Proposition\nobreakspace 1.2.15\null \nobreakspace\textup{{\textup  {(ii)}}\null }}, \lk{section*.86}{Proposition\nobreakspace 1.2.15\null \nobreakspace\textup{{\textup  {(iv)}}\null }}).
Thus $\nu^*=\nu^!\colon\Mol(D)\to\Mol(D')$ (\lk{lemma.3.1.5}{Lemma\nobreakspace 3.1.5\null }) is the base change of that left fibration along $\Mol(D')\hookrightarrow(\Free_n)_{D'/}$.
The displayed equivalence follows by applying the arrow-lifting property of a left fibration.
For $(E,b)\in\Mol(D)$, taking undercategories at $(E,b)$ of the commutative triangle formed by $\nu^*\colon(\Free_n)_{D/}\to(\Free_n)_{D'/}$ and the forgetful projections to $\Free_n$ yields a commutative triangle into $(\Free_n)_{E/}$.
Restricting to the full subcategories of active functors gives $\operatorname{forg}_{(E,b\circ\nu)}\circ\nu^*_{(E,b)/}\simeq\operatorname{forg}_{(E,b)}$ (\lk{lemma.3.2.1}{Lemma\nobreakspace 3.2.1\null }), so $\nu^*_{(E,b)/}$ is an equivalence by two-out-of-three.
Passing to maximal subgroupoids (\cite[{Theorem~4.6.4.19, \href{https://kerodon.net/tag/01KU}{Tag\nobreakspace 01KU}}]{Lur18}) yields the corresponding commutativity on $\ev_0$-fibres.
\end{proof}

\begin{theorem}[Descent, profiles, composition, and identities]
\label{thm:mola-descent}
Let $n\geq0$.
\begin{enumerate}[label=\textup{(\roman*)}]
  \item\ilb{item:mola-descent-descent} \emph{Descent.}
  Let $I$ be a small $\infty$-category and let $X\colon I^{\triangleright}\to\Catn{n}$ be a colimit diagram all of whose values, including the cone point $X_\infty$, lie in $\Free_n$.
  Then restriction along the colimit legs $u_i\colon X_i\to X_\infty$ induces an equivalence in $\CatInf$
  \[
    \Mol(X_\infty)\xrightarrow{\ \simeq\ }\lim_{i\in I^{\op}}\Mol(X_i).
  \]
  \item\ilb{item:mola-descent-profiles} \emph{Profiles.}
  For every $n\geq1$, restriction along the hemispheres $c_{n-1}\to\partial c_n$ and the proper faces $c_i\to\partial c_n$ induces equivalences
  \[
    \partial\Mol_n\xrightarrow{\ \simeq\ }\Mol_{n-1}\mathop{\times}_{\partial\Mol_{n-1}}\Mol_{n-1}\xrightarrow{\ \simeq\ }\lim_{(i,\epsilon)\in\Face_n^{\op}}\Mol_i.
  \]
  \item\ilb{item:mola-descent-composition} \emph{Composition.}
  For $0\leq i<n$, restriction along the two inclusions $c_n\to c_n\amalg_{c_i}c_n$ induces an equivalence
  \[
    \Mol(c_n\mathop{\amalg}_{c_i}c_n)\xrightarrow{\ \simeq\ }\Mol_n\mathop{\times}_{\Mol_i}\Mol_n,
  \]
  formed along $\partial_i^+$ on the first factor and $\partial_i^-$ on the second.
  The functor $\nabla_{i,n}^*$, composed with the inverse of this equivalence, is a left fibration $\Mol_n\times_{\Mol_i}\Mol_n\to\Mol_n$.
  For every $((P,p),(Q,q))\in\Mol_n\times_{\Mol_i}\Mol_n$ with $(R,r)=\partial_i^+(P,p)\simeq\partial_i^-(Q,q)$, its value is $(P\amalg_RQ,(p\amalg_rq)\circ\nabla_{i,n})$, with inert pushout legs $P,Q\inertto P\amalg_RQ$ and $\Gen(P\amalg_RQ)\simeq\Gen(P)\amalg_{\Gen(R)}\Gen(Q)$.
  \item\ilb{item:mola-descent-identity-extension} \emph{Identity extension.}
  For $n\geq1$, precomposition with the unit $\walkingid\colon c_n\actto c_{n-1}$ defines a fully faithful left fibration
  \[
    \walkingid^*\colon\Mol_{n-1}\hookrightarrow\Mol_n,
    \qquad (Q,q)\longmapsto(Q,q\circ\walkingid),
  \]
  whose essential image is a cosieve of $\Mol_n$.
\end{enumerate}
\end{theorem}

For cores and globular decompositions, the descent clause has the form of the active-map Segal condition in Chu and Haugseng's definition of extendability \cite[{Definition~8.5}]{CH21}.

\begin{proof}[prf:mola-descent]
\emph{Assertion~\lk{section*.275}{\textup{{\textup  {(i)}}\null }}.}
We show that the comparison functor $H\colon\Mol(X_\infty)\to L$ is an equivalence.

\emph{Step~1: $L$ and $\widetilde L$ are full subcategories of $\Fun(I,\Catn{n})_{X|_I/}$ and $\Fun(I^{\triangleright},\Catn{n})_{X/}$.}
By \lk{lemma.3.1.3}{Lemma\nobreakspace 3.1.3\null }, \lk{corollary.3.1.17}{Corollary\nobreakspace 3.1.17\null }, and \cite[{Proposition~8.6.8.13, \href{https://kerodon.net/tag/05WP}{Tag\nobreakspace 05WP}}]{Lur18}, the limit $L=\lim_{i\in I^{\op}}\Mol(X_i)$ in $\CatInf$ identifies with $\Sect^{\mathrm{cart}}_I(I\times_{\Free_n}\cA_n)$, while evaluation at the terminal vertex $\infty\in I^{\triangleright}$ identifies $\Mol(X_\infty)$ with $\widetilde L=\Sect^{\mathrm{cart}}_{I^{\triangleright}}(I^{\triangleright}\times_{\Free_n}\cA_n)$.
Under these identifications, the comparison functor $H\colon\Mol(X_\infty)\to L$ is restriction $\mathrm{incl}^*$ along the full inclusion $\mathrm{incl}\colon I\hookrightarrow I^{\triangleright}$.
Since $\Free_n\hookrightarrow\Catn{n}$ and $\cA_n\hookrightarrow\Fun([1],\Free_n)$ (\lk{notation.3.1.2}{Notation\nobreakspace 3.1.2\null }) are full, \cite[{Theorem~4.6.4.19, \href{https://kerodon.net/tag/01KU}{Tag\nobreakspace 01KU}}]{Lur18} embeds $L$ as a full subcategory of $\Fun(I,\Catn{n})_{X|_I/}$ and $\widetilde L$ as a full subcategory of $\Fun(I^{\triangleright},\Catn{n})_{X/}$.
An object of $L$ is a natural transformation $a\colon X|_I\Rightarrow E$ with active components, free values $E_i$, and inert transition maps $E(\alpha)$ (\lk{lemma.3.1.3}{Lemma\nobreakspace 3.1.3\null }).

\emph{Step~2: $\mathrm{incl}_!\dashv\mathrm{incl}^*$ restricts to an adjunction $G\dashv H$ with invertible unit.}
Since $\Catn{n}$ admits small colimits, left Kan extension along the full inclusion $\mathrm{incl}$ defines a left adjoint $\mathrm{incl}_!\colon\Fun(I,\Catn{n})\rightleftarrows\Fun(I^{\triangleright},\Catn{n})\colon\mathrm{incl}^*$ whose unit $\eta\colon\id\xrightarrow{\simeq}\mathrm{incl}^*\mathrm{incl}_!$ is an equivalence and whose value at $\infty$ is $\colim_I$ (\cite[{Corollary~7.3.6.15, \href{https://kerodon.net/tag/030S}{Tag\nobreakspace 030S}}]{Lur18}, \cite[{Corollary~7.3.6.3, \href{https://kerodon.net/tag/030B}{Tag\nobreakspace 030B}}]{Lur18}).
Because $X\colon I^{\triangleright}\to\Catn{n}$ is a colimit diagram, the counit $\mathrm{incl}_!(X|_I)\xrightarrow{\simeq}X$ is an equivalence; taking slice mapping-space fibres over $b\colon X\to F$ and $\mathrm{incl}^*b$ (\cite[{Corollary~4.6.8.18, \href{https://kerodon.net/tag/02R3}{Tag\nobreakspace 02R3}}]{Lur18}, \cite[{dual of Corollary~6.2.6.2, \href{https://kerodon.net/tag/02J9}{Tag\nobreakspace 02J9}}]{Lur18}) shows that $\mathrm{incl}_!$ and $\mathrm{incl}^*$ induce an adjunction $\Fun(I,\Catn{n})_{X|_I/}\rightleftarrows\Fun(I^{\triangleright},\Catn{n})_{X/}$ whose unit $\eta$ remains an equivalence.
For every $(E,a)\in L$, the diagram $E$ lifts along $\Free\colon\Cpd_n\xrightarrow{\simeq}(\Free_n)^{\Inert}$, so $(\mathrm{incl}_!E)_\infty\simeq\colim_I E$ lies in $\Free_n$ with inert cocone legs (\lk{theorem.2.6.2}{Theorem\nobreakspace 2.6.2\null }, \lk{lemma.2.1.7}{Lemma\nobreakspace 2.1.7\null }), while $(\mathrm{incl}_!a)_\infty\colon X_\infty\to(\mathrm{incl}_!E)_\infty$ is a colimit of active arrows in $\Fun([1],\Catn{n})$, hence active (\lk{section*.83}{Proposition\nobreakspace 1.2.15\null \nobreakspace\textup{{\textup  {(i)}}\null }}).
For every $i\in I$, the naturality square of $\mathrm{incl}_!a$ over $i\to\infty$ has inert right edge $E_i\inertto(\mathrm{incl}_!E)_\infty$ and is therefore $\ev_0$-cartesian (\lk{lemma.3.1.3}{Lemma\nobreakspace 3.1.3\null }).
Hence $\mathrm{incl}_!(E,a)\in\widetilde L$, and $\mathrm{incl}_!\dashv\mathrm{incl}^*$ restricts to an adjunction $G\colon L\rightleftarrows\widetilde L\colon H$ with invertible unit $\id_L\xrightarrow{\simeq}HG$.

\emph{Step~3: the counit of $G\dashv H$ is invertible.}
It remains to check that the counit $\xi_{(F,b)}\colon GH(F,b)\to(F,b)$ is an equivalence for every $(F,b)\in\widetilde L$ with cone-point value $(F_\infty,b_\infty)\in\Mol(X_\infty)$.
On $I$, $\mathrm{incl}^*\xi_{(F,b)}$ is inverse to the equivalence $\eta_{H(F,b)}$ by the triangle identity; at $\infty$, $\xi_{(F,b)}$ is the colimit comparison map $m\colon\colim_I F_i\to F_\infty$ under $X_\infty$.
Applying \lk{lemma.3.1.8}{Lemma\nobreakspace 3.1.8\null }\lk{section*.256}{\textup{{\textup  {(ii)}}\null }}--\lk{section*.257}{\textup{{\textup  {(iii)}}\null }} to $X|_I\to\const_{X_\infty}$ identifies $F|_I\to\const_{F_\infty}$ with the inert diagram $I\to(\Free_n)^{\Inert}_{/F_\infty}$ of supports of $b_\infty\circ u_i$.
By \lk{lemma.3.1.12}{Lemma\nobreakspace 3.1.12\null }, $(\colim_I F_i,(GH(F,b))_\infty,m)$ is a support of $\colim_I(b_\infty\circ u_i)\simeq b_\infty$, so $m$ is inert; since $m\circ(GH(F,b))_\infty\simeq b_\infty$ with both $(GH(F,b))_\infty$ and $b_\infty$ active, left cancellation (\lk{proposition.1.2.15}{Proposition\nobreakspace 1.2.15\null }\lk{section*.86}{\textup{{\textup  {(iv)}}\null }}--\lk{section*.87}{\textup{{\textup  {(v)}}\null }}) forces $m$ to be an equivalence.
Hence $\xi_{(F,b)}$ is a pointwise equivalence, so $H\colon\Mol(X_\infty)\xrightarrow{\simeq}L$ is an equivalence in $\CatInf$.

\emph{Assertion~\lk{section*.276}{\textup{{\textup  {(ii)}}\null }}.}
By \lk{notation.1.1.26}{Notation\nobreakspace 1.1.26\null } and \lk{section*.57}{Lemma\nobreakspace 1.1.27\null \nobreakspace\textup{{\textup  {(i)}}\null }}, $\partial c_n$ is both the pushout $c_{n-1}\amalg_{\partial c_{n-1}}c_{n-1}$ and the colimit $\colim_{(i,\epsilon)\in\Face_n}c_i$ in $\Catn{n}$, with all values in $\Free_n$ (\lk{lemma.2.1.9}{Lemma\nobreakspace 2.1.9\null }); applying~\lk{section*.275}{\textup{{\textup  {(i)}}\null }} and \lk{lemma.3.1.9}{Lemma\nobreakspace 3.1.9\null } yields both equivalences.

\emph{Assertion~\lk{section*.277}{\textup{{\textup  {(iii)}}\null }}.}
The pushout $c_n\amalg_{c_i}c_n$ in $\Catn{n}$ (\lk{section*.50}{Proposition\nobreakspace 1.1.21\null \nobreakspace\textup{{\textup  {(i)}}\null }}) is formed along computad maps $\sigma_i^\pm\colon c_i\inertto c_n$ (\lk{lemma.2.1.9}{Lemma\nobreakspace 2.1.9\null }), so $c_n\amalg_{c_i}c_n\in\Free_n$ (\lk{lemma.2.1.7}{Lemma\nobreakspace 2.1.7\null }).
Applying~\lk{section*.275}{\textup{{\textup  {(i)}}\null }} and \lk{lemma.3.1.9}{Lemma\nobreakspace 3.1.9\null } gives $\Mol(c_n\amalg_{c_i}c_n)\xrightarrow{\simeq}\Mol_n\times_{\Mol_i}\Mol_n$ along $\partial_i^+$ on the first factor and $\partial_i^-$ on the second (\lk{notation.1.1.10}{Notation\nobreakspace 1.1.10\null }).
The inverse $G$ sends $((P,p),(Q,q))$ over $(R,r)$ to $(P\amalg_RQ,p\amalg_rq)$, where $P\amalg_RQ\simeq\Free(\Gen(P)\amalg_{\Gen(R)}\Gen(Q))$ with inert legs $P,Q\inertto P\amalg_RQ$.
Since $\nabla_{i,n}\in\Act$ (\lk{section*.91}{Corollary\nobreakspace 1.2.16\null \nobreakspace\textup{{\textup  {(ii)}}\null }}), the composite $\nabla_{i,n}^*\circ G$ is a left fibration by \lk{lemma.3.2.2}{Lemma\nobreakspace 3.2.2\null } with the stated object formula.

\emph{Assertion~\lk{section*.278}{\textup{{\textup  {(iv)}}\null }}.}
Because $\walkingid\colon c_n\actto c_{n-1}$ is active (\lk{section*.91}{Corollary\nobreakspace 1.2.16\null \nobreakspace\textup{{\textup  {(ii)}}\null }}), precomposition $\pi=\walkingid^*\colon\Mol_{n-1}\to\Mol_n$ is a left fibration whose fibre over every $(P,p)\in\Mol_n$ is equivalent to $\fib_p(\walkingid^*\colon\Map(c_{n-1},P)\to\Map(c_n,P))$ (\lk{lemma.3.2.2}{Lemma\nobreakspace 3.2.2\null }, \lk{lemma.3.1.9}{Lemma\nobreakspace 3.1.9\null }).
By \lk{section*.60}{Proposition\nobreakspace 1.1.28\null \nobreakspace\textup{{\textup  {(i)}}\null }}, every such fibre is empty or contractible (\lk{lemma.1.1.5}{Lemma\nobreakspace 1.1.5\null }).
Let $e,e'\in\Mol_{n-1}$ and $f\colon\pi(e)\to\pi(e')$ in $\Mol_n$, and choose a $\pi$-cocartesian lift $\tilde f\colon e\to f_!(e)$ in $\Mol_{n-1}$ (dual of \cite[{Proposition~5.1.4.15, \href{https://kerodon.net/tag/01UM}{Tag\nobreakspace 01UM}}]{Lur18}).
By the dual of \cite[{Proposition~5.1.3.11, \href{https://kerodon.net/tag/01U8}{Tag\nobreakspace 01U8}}]{Lur18}, the fibre of $\pi\colon\Map_{\Mol_{n-1}}(e,e')\to\Map_{\Mol_n}(\pi(e),\pi(e'))$ over $f$ is equivalent to $\Map_{(\Mol_{n-1})_{\pi(e')}}(f_!(e),e')$.
Since the fibre $(\Mol_{n-1})_{\pi(e')}$ is nonempty and $(-1)$-truncated, this mapping space is contractible; hence $\pi$ is fully faithful.
Finally, let $e_0\in\Mol_{n-1}$, let $u\colon\pi(e_0)\xrightarrow{\simeq}x$ be an equivalence in $\Mol_n$, and let $g\colon x\to y$ be a morphism of $\Mol_n$.
A $\pi$-cocartesian lift $e_0\to e_1$ of $g\circ u$ satisfies $\pi(e_1)\simeq y$, so $y$ lies in the essential image of $\pi$.
Hence the essential image of $\walkingid^*$ is a cosieve of $\Mol_n$.
\end{proof}

\begin{definition}[Composition of molecules]
\label{def:mola-composition}
Let $0\leq i<n$.
The left fibration $\Mol_n\times_{\Mol_i}\Mol_n\to\Mol_n$ of \lk{section*.277}{Theorem\nobreakspace 3.2.3\null \nobreakspace\textup{{\textup  {(iii)}}\null }} is denoted $\circ_i$.
For $((P,p),(Q,q))\in\Mol_n\times_{\Mol_i}\Mol_n$ with $(R,r)=\partial_i^+(P,p)\simeq\partial_i^-(Q,q)$, we write
\[
  Q\circ_iP=\bigl(P\mathop{\amalg}_RQ,\,(p\amalg_rq)\circ\nabla_{i,n}\bigr)
\]
for its image.
\end{definition}

\begin{proposition}[Identity molecules are the molecules without top generators]
\label{prop:mola-identity-molecules}
Let $n\geq1$.
An $n$-molecule $(P,p)\in\Mol_n$ lies in the essential image of $\walkingid^*\colon\Mol_{n-1}\hookrightarrow\Mol_n$ (\lk{section*.278}{Theorem\nobreakspace 3.2.3\null \nobreakspace\textup{{\textup  {(iv)}}\null }}) if and only if $\Gen_n(P)=\varnothing$.
\end{proposition}
\begin{proof}[prf:mola-identity-molecules]
If $(P,p)\simeq\walkingid^*(Q,q)=(Q,q\circ\walkingid)$ with $(Q,q)\in\Mol_{n-1}$, then $P\simeq Q\in\Free_{n-1}$ (\lk{lemma.3.1.9}{Lemma\nobreakspace 3.1.9\null }), so $\Gen(P)\in\Cpd_{n-1}\hookrightarrow\Cpd_n$ (\lk{notation.2.6.4}{Notation\nobreakspace 2.6.4\null }, \lk{notation.2.1.4}{Notation\nobreakspace 2.1.4\null }) and hence $\Gen_n(P)=\varnothing$.

Conversely, suppose $\Gen_n(P)=\varnothing$.
Then $\Gen(P)\simeq\Gen(P)_{\leq n-1}\in\Cpd_{n-1}$ (\lk{notation.2.1.4}{Notation\nobreakspace 2.1.4\null }), so $P\simeq\Free\Gen(P)\in\Free_{n-1}\hookrightarrow\Catn{n-1}$ (\lk{corollary.2.6.9}{Corollary\nobreakspace 2.6.9\null }).
By \lk{lemma.1.1.32}{Lemma\nobreakspace 1.1.32\null }, $\walkingid^*\colon\Map(c_{n-1},P)\to\Map(c_n,P)$ is an equivalence, so there exists $q\colon c_{n-1}\to P$ with $q\circ\walkingid\simeq p$.
Since $\walkingid$ and $q\circ\walkingid\simeq p$ are active (\lk{section*.91}{Corollary\nobreakspace 1.2.16\null \nobreakspace\textup{{\textup  {(ii)}}\null }}), left cancellation (\lk{section*.86}{Proposition\nobreakspace 1.2.15\null \nobreakspace\textup{{\textup  {(iv)}}\null }}) makes $q$ active in $\Catn{n}$, hence active in $\Catn{n-1}$ (\lk{section*.97}{Lemma\nobreakspace 1.2.18\null \nobreakspace\textup{{\textup  {(i)}}\null }}).
Thus $(P,q)\in\Mol_{n-1}$ and $(P,p)\simeq\walkingid^*(P,q)$.
\end{proof}

\section{Atoms and presheaves}\label{sec:mola-atoms}

\begin{definition}[Atoms]
\label{def:mola-atoms}
Let $n\geq1$, and let $B=(\partial c_n\xactto[\beta]B)\in\partial\Mol_n$ (\lk{definition.3.1.1}{Definition\nobreakspace 3.1.1\null }).
Let $a_\beta\colon c_n\to B[\beta]=B\amalg_{\partial c_n}c_n$ be the cobase change of $\beta$ along $\partial c_n\to c_n$; it is active (\lk{section*.83}{Proposition\nobreakspace 1.2.15\null \nobreakspace\textup{{\textup  {(i)}}\null }}), and $B[\beta]\simeq\Free(\Gen(B),\ast,\beta)\in\Free_n$ (\lk{definition.2.1.2}{Definition\nobreakspace 2.1.2\null }).
The \emph{atom} on $B$ is
\[
  \At(B)=\bigl(B[\beta],\,a_\beta\bigr)\in\Mol_n.
\]
For $n=0$ and the unique $0$-profile $\varnothing\in\partial\Mol_0\simeq\ast$ (\lk{lemma.3.1.18}{Lemma\nobreakspace 3.1.18\null }), set $\At(\varnothing)=(c_0,\id_{c_0})\in\Mol_0$.
An \emph{$n$-atom} is an object of $\Mol_n$ equivalent to $\At(B)$ for some $B\in\partial\Mol_n$.
\end{definition}

\begin{definition}[Atomic computads]
\label{def:mola-atomic-computads}
Let $n\geq0$.
The $\infty$-category of \emph{atomic $n$-computads} is the full subcategory $\Atom_n\hookrightarrow\Cpd_n$ spanned by the generating computads $\Gen(A)$ of all $k$-atoms $A\in\Mol_k$ with $0\leq k\leq n$ (\lk{definition.3.3.1}{Definition\nobreakspace 3.3.1\null }), regarded in $\Cpd_n$ via $\Cpd_k\hookrightarrow\Cpd_n$ (\lk{notation.2.1.4}{Notation\nobreakspace 2.1.4\null }).
\end{definition}

\begin{theorem}[Atoms are left adjoint to boundaries]
\label{thm:mola-atom-adjunction}
Let $n\geq0$.
Boundary restriction $\partial\colon\Mol_n\to\partial\Mol_n$ (\lk{definition.3.1.10}{Definition\nobreakspace 3.1.10\null }) admits a fully faithful left adjoint $\At\colon\partial\Mol_n\hookrightarrow\Mol_n$ sending $B\mapsto\At(B)$ (\lk{definition.3.3.1}{Definition\nobreakspace 3.3.1\null }), whose unit $\id_{\partial\Mol_n}\xrightarrow{\simeq}\partial\circ\At$ is an equivalence.
For $n\geq1$ and every $B\in\partial\Mol_n$, the pushout leg $B\inertto\At(B)$ is inert and exhibits the unit equivalence $B\xrightarrow{\simeq}\partial\At(B)$.
\end{theorem}
\begin{proof}[prf:mola-atom-adjunction]
For $n=0$, $\Mol_0\simeq\ast\simeq\partial\Mol_0$ (\lk{lemma.3.1.18}{Lemma\nobreakspace 3.1.18\null }), so $\At$ and $\partial$ are inverse equivalences.
Let $n\geq1$, let $B=(\partial c_n\xactto[\beta]B)\in\partial\Mol_n$, and let $(Q,q)\in\Mol_n$.
Mapping $\At(B)=B\amalg_{\partial c_n}c_n$ into $Q$ under $c_n$ and applying \lk{lemma.1.2.10}{Lemma\nobreakspace 1.2.10\null } to $\beta\in\Act$ (\lk{definition.1.2.13}{Definition\nobreakspace 1.2.13\null }) and $j_{q|_{\partial c_n}}\colon\Supp(q|_{\partial c_n})\inertto Q$ gives natural equivalences
\begin{equations*}[rL]
  \Map_{\Mol_n}\bigl(\At(B),(Q,q)\bigr)
  &\simeq\Map_{\partial c_n/}\bigl((B,\beta),(Q,q|_{\partial c_n})\bigr)\\
  &\xleftarrow{\ \simeq\ }
  \Map_{\partial c_n/}\bigl((B,\beta),(\Supp(q|_{\partial c_n}),s_{q|_{\partial c_n}})\bigr)
  =\Map_{\partial\Mol_n}\bigl(B,\partial(Q,q)\bigr),
\end{equations*}
exhibiting $\At\dashv\partial$ \cite[{dual of Corollary~6.2.6.2, \href{https://kerodon.net/tag/02J9}{Tag\nobreakspace 02J9}}]{Lur18}.
The pushout leg $\mathrm{in}_B\colon B\to B\amalg_{\partial c_n}c_n$ realizes $(\Gen(B),\varnothing)\to(\Gen(B),\ast,\beta)$, hence is inert (\lk{theorem.2.6.2}{Theorem\nobreakspace 2.6.2\null }).
Since $\beta\in\Act$ and $\mathrm{in}_B\circ\beta\simeq a_\beta|_{\partial c_n}$, $(B,\beta,\mathrm{in}_B)$ supports $a_\beta|_{\partial c_n}$, so the unit $B\to\partial\At(B)$ is an equivalence and $\At$ is fully faithful.
\end{proof}

\begin{proposition}[Generators are the cells supported on atoms]
\label{prop:mola-generator-supports}
Let $n\geq0$, let $X\in\Cpd_n$, and let $0\leq k\leq n$.
A $k$-cell $x\colon c_k\to\Free X$ lies in $\im(\gamma_{X,k})$ (\lk{definition.2.1.8}{Definition\nobreakspace 2.1.8\null }) if and only if its marked support $(\Supp(x),s_x)\in\Mol_k$ is a $k$-atom (\lk{definition.3.3.1}{Definition\nobreakspace 3.3.1\null }).
For $k\geq1$ and $e\in\Gen_k(X)$ with attaching sphere $\beta_e=\partial_k(e)$, the marked support of $\gamma_{X,k}(e)$ is $\At(\Supp(\beta_e),s_{\beta_e})$; for $k=0$ it is $\At(\varnothing)=(c_0,\id_{c_0})$.
\end{proposition}
\begin{proof}[prf:mola-generator-supports]
Let $k=0$ and $x\colon c_0\to\Free X$.
Then $x$ factors as $c_0\to(\Free X)_{\leq0}\xrightarrow{b_0}\Free X$, a composite of inert functors (\lk{section*.95}{Lemma\nobreakspace 1.2.17\null \nobreakspace\textup{{\textup  {(iii)}}\null }}, \lk{corollary.2.6.9}{Corollary\nobreakspace 2.6.9\null }), so $x$ is inert (\lk{section*.84}{Proposition\nobreakspace 1.2.15\null \nobreakspace\textup{{\textup  {(ii)}}\null }}) and its marked support is $(c_0,\id_{c_0})=\At(\varnothing)$.
Moreover, $\gamma_{X,0}$ is an equivalence (\lk{definition.2.1.8}{Definition\nobreakspace 2.1.8\null }, \lk{corollary.2.4.1}{Corollary\nobreakspace 2.4.1\null }).

Now let $1\leq k\leq n$.
For $e\in\Gen_k(X)$, \lk{corollary.2.6.10}{Corollary\nobreakspace 2.6.10\null } and \lk{corollary.2.4.1}{Corollary\nobreakspace 2.4.1\null } reduce to $\gamma_{X_{\leq k}}(e)\colon c_k\to F[\partial_k]$ in $\Catn{k}$, where $F=\Free(X_{\leq k-1})$.
For a support $(S,s,j)$ of $\beta_e=\partial_k(e)\colon\partial c_k\to F$ in $\Catn{k-1}$, we have $(S,s)\in\partial\Mol_k$ (\lk{corollary.2.6.8}{Corollary\nobreakspace 2.6.8\null }).
By \lk{theorem.2.3.25}{Theorem\nobreakspace 2.3.25\null } (with $\ast\xrightarrow{e}\Gen_k(X)$), the induced map $j[e]\colon S\amalg_{\partial c_k}c_k\inertto F[\partial_k]$ is inert with $j[e]\circ a_s\simeq\gamma_{X_{\leq k}}(e)$ and $a_s\in\Act$, so $(\At(S,s),j[e])$ supports $\gamma_{X_{\leq k}}(e)$.

Conversely, if a $k$-cell $x\colon c_k\to\Free X$ has marked support $(\Supp(x),s_x)\simeq\At(B)$, then the mark $a_\beta$ of $\At(B)$ lies in $\im(\gamma_{\Gen(\At B)})$ and is primitive in $\At(B)$ (\lk{proposition.2.5.3}{Proposition\nobreakspace 2.5.3\null }).
Hence $s_x$ is primitive in $\Supp(x)$, so $x\simeq j_x\circ s_x$ is primitive in $\Free X$ (\lk{lemma.2.5.4}{Lemma\nobreakspace 2.5.4\null }) and lies in $\im(\gamma_{X,k})$ (\lk{corollary.2.4.1}{Corollary\nobreakspace 2.4.1\null }, \lk{proposition.2.5.3}{Proposition\nobreakspace 2.5.3\null }).
\end{proof}

\begin{notation}[Generator supports]
\label{not:mola-generator-support}
Let $1\leq k\leq n$, let $P\in\Free_n$, and let $e\in\Gen_k(P)$ with attaching sphere $\beta_e=\partial_k(e)\colon\partial c_k\to P_{\leq k-1}$.
Write $B_e=(\Supp(\beta_e),s_{\beta_e})\in\partial\Mol_k$ and $A_e=\At(B_e)\in\Mol_k$, and write $j_e=j_{\gamma(e)}\colon A_e\inertto P$ for the inert support map of $\gamma(e)$ (\lk{definition.1.3.1}{Definition\nobreakspace 1.3.1\null }, \lk{proposition.3.3.4}{Proposition\nobreakspace 3.3.4\null }), called the \emph{generator support} of $e$.
\end{notation}

\begin{corollary}[Atoms are the molecules with primitive mark]
\label{cor:mola-atoms-primitive}
Let $n\geq1$.
An $n$-molecule $(P,p)\in\Mol_n$ is an $n$-atom if and only if $p$ is primitive (\lk{definition.2.5.2}{Definition\nobreakspace 2.5.2\null }), if and only if the counit $\At(\partial P)\to P$ (\lk{theorem.3.3.3}{Theorem\nobreakspace 3.3.3\null }) is an equivalence.
\end{corollary}
\begin{proof}[prf:mola-atoms-primitive]
Since $(P,p,\id_P)$ is its own support, \lk{proposition.3.3.4}{Proposition\nobreakspace 3.3.4\null } shows that $(P,p)$ is an $n$-atom if and only if $p\in\im(\gamma_{\Gen(P)})$, which holds if and only if $p$ is primitive (\lk{proposition.2.5.3}{Proposition\nobreakspace 2.5.3\null }).
Moreover, $\At(\partial P)\to P$ is an equivalence if and only if $P$ lies in the essential image of the fully faithful left adjoint $\At$ (\lk{theorem.3.3.3}{Theorem\nobreakspace 3.3.3\null }).
\end{proof}

\begin{theorem}[Atoms generate molecules]
\label{thm:mola-atoms-generate}
For $n\geq1$, $\Mol_n$ is the smallest replete full subcategory $\cW$ of $(\Catn{n})_{c_n/}$ such that $\walkingid^*Q\in\cW$ for every $Q\in\Mol_{n-1}$, $\At(B)\in\cW$ for every $B\in\partial\Mol_n$, and $Q\circ_iP\in\cW$ for every $0\leq i<n$ and every $(P,Q)\in\Mol_n\times_{\Mol_i}\Mol_n$ with $P,Q\in\cW$ (\lk{definition.3.2.4}{Definition\nobreakspace 3.2.4\null }, \lk{definition.3.3.1}{Definition\nobreakspace 3.3.1\null }).
\end{theorem}

For regular directed complexes, Hadzihasanovic gives the corresponding inductive definition of molecules \cite[{Definition~3.3.2}]{Had24}.
\begin{proof}[prf:mola-atoms-presheaves]
Closure of $\Mol_n$ under $\walkingid^*$, $\At$, and $\circ_i$ holds by \lk{theorem.3.2.3}{Theorem\nobreakspace 3.2.3\null }\lk{section*.277}{\textup{{\textup  {(iii)}}\null }}, \lk{section*.278}{\textup{{\textup  {(iv)}}\null }} and \lk{definition.3.3.1}{Definition\nobreakspace 3.3.1\null }.
Let $\cW\hookrightarrow(\Catn{n})_{c_n/}$ be a replete full subcategory containing all $\walkingid^*Q$ and $\At(B)$, and closed under $Q\circ_iP$ ($0\leq i<n$) for composable pairs in $\Mol_n$ belonging to $\cW$.
Let $V\subseteq\Map(c_n,\Univ{n})$ be the union of components of those $z\in\Map(c_n,\Univ{n})$ with $(\Supp(z),s_z)\in\cW$.
By \lk{lemma.2.7.3}{Lemma\nobreakspace 2.7.3\null }, $\Univ{n}\simeq\Univ{n-1}[\id]$ with $\Gen_n(U_n(\{\bullet\}))\simeq\Map(\partial c_n,\Univ{n-1})$.
We check the three closure conditions of \lk{proposition.2.3.26}{Proposition\nobreakspace 2.3.26\null }:
\begin{enumerate}[label=\textup{(\alph*)}]
  \item \emph{Identities.}
  For $w\in\Map(c_{n-1},\Univ{n})$, \lk{lemma.3.1.9}{Lemma\nobreakspace 3.1.9\null } and \lk{section*.261}{Lemma\nobreakspace 3.1.12\null \nobreakspace\textup{{\textup  {(i)}}\null }} give
  \[
    \bigl(\Supp(w\walkingid),s_{w\walkingid}\bigr)\simeq\walkingid^*\bigl(\Supp(w),s_w\bigr)\in\cW.
  \]
  \item \emph{Generators.}
  For $e\in\Gen_n(U_n(\{\bullet\}))$, \lk{proposition.3.3.4}{Proposition\nobreakspace 3.3.4\null } gives
  \[
    \bigl(\Supp(\gamma(e)),s_{\gamma(e)}\bigr)\simeq\At\bigl(\Supp(e),s_e\bigr)\in\cW.
  \]
  \item \emph{Compositions.}
  For a composable pair $(z_1,z_2,\theta)$ in $V$ in direction $0\leq i<n$, \lk{lemma.3.1.9}{Lemma\nobreakspace 3.1.9\null }, \lk{lemma.3.1.11}{Lemma\nobreakspace 3.1.11\null }, and \lk{section*.262}{Lemma\nobreakspace 3.1.12\null \nobreakspace\textup{{\textup  {(ii)}}\null }} give
  \[
    \bigl(\Supp(z_2\circ_iz_1),s_{z_2\circ_iz_1}\bigr)\simeq\bigl(\Supp(z_2),s_{z_2}\bigr)\circ_i\bigl(\Supp(z_1),s_{z_1}\bigr)\in\cW.
  \]
\end{enumerate}
By \lk{proposition.2.3.26}{Proposition\nobreakspace 2.3.26\null }, $V=\Map(c_n,\Univ{n})$; hence every $(P,p)\in\Mol_n$ satisfies (\lk{proposition.3.1.16}{Proposition\nobreakspace 3.1.16\null })
\[
  (P,p)\simeq\bigl(\Supp(\operatorname{str}_P\circ p),\,s_{\operatorname{str}_P\circ p}\bigr)\in\cW. \qedhere
\]
\end{proof}

\begin{construction}[Boundary supports and profiled generators]
\label{con:mola-profiled-generators-setup}
Let $n\geq0$, and fix $0\leq k\leq n$.
The space $(\partial\Mol_k)^{\simeq}$ is small (\lk{corollary.3.1.17}{Corollary\nobreakspace 3.1.17\null }, \lk{lemma.3.1.9}{Lemma\nobreakspace 3.1.9\null }).
\begin{enumerate}[label=\textup{(\arabic*)}]
  \item\ilb{item:mola-profiled-generators-setup-varpi} \emph{Boundary-support maps.}
  For $k\geq1$ and $C\in\Cpd_{k-1}$, the \emph{boundary-support map}
  \[
    \varpi_C\colon\Map(\partial c_k,\Free C)\longrightarrow(\partial\Mol_k)^{\simeq},
    \qquad
    f\longmapsto\bigl(\Supp(f),s_f\bigr),
  \]
  natural in $C\in\Cpd_{k-1}$, is the boundary family of \lk{section*.271}{Proposition\nobreakspace 3.1.19\null \nobreakspace\textup{{\textup  {(iii)}}\null }}.
  \item\ilb{item:mola-profiled-generators-setup-genk} \emph{Profiled generator functors.}
  Define the \emph{profiled $k$-generator functor} $\Gen_k^{\partial}\colon\Cpd_n\to\Spa_{/(\partial\Mol_k)^{\simeq}}$ on $X\in\Cpd_n$ by
  \[
    \Gen_k^{\partial}(X)=
    \left\{\begin{equations*}[l'l][t]
      \bigl(\Gen_0(X)\to(\partial\Mol_0)^{\simeq}\simeq\ast\bigr), & k=0,\\
      \Bigl(\Gen_k(X)\xrightarrow{\ \partial_k\ }\Map\bigl(\partial c_k,\Free X_{\leq k-1}\bigr)\xrightarrow{\ \varpi_{X_{\leq k-1}}\ }(\partial\Mol_k)^{\simeq}\Bigr), & k\geq1,
    \end{equations*}\right.
  \]
  where for $k=0$ the map is the unique morphism to the terminal space.
  \item\ilb{item:mola-profiled-generators-setup-atoms} \emph{Atom functors.}
  Let
  \[
    \Gen\At_k\colon(\partial\Mol_k)^{\simeq}\longrightarrow\Atom_n\hookrightarrow\Cpd_n,
    \qquad
    B\longmapsto\Gen(\At B),
  \]
  be the functor induced by $\At$ and $\Gen$ (\lk{definition.3.3.1}{Definition\nobreakspace 3.3.1\null }, \lk{definition.3.3.2}{Definition\nobreakspace 3.3.2\null }, \lk{theorem.3.3.3}{Theorem\nobreakspace 3.3.3\null }, \lk{notation.2.6.4}{Notation\nobreakspace 2.6.4\null }).
\end{enumerate}
\end{construction}

\begin{lemma}[Fibres of boundary supports and profiled generators are labellings]
\label{lem:mola-boundary-supports}
Let $n\geq0$, with $\varpi_C$ and $\Gen_k^{\partial}$ as in \lk{construction.3.3.8}{Construction\nobreakspace 3.3.8\null }, and write $\mathscr B_k=(\partial\Mol_k)^{\simeq}$ for $k\geq0$.
\begin{enumerate}[label=\textup{(\roman*)}]
  \item\ilb{item:mola-boundary-supports-support-map}
    For $k\geq1$, $C\in\Cpd_{k-1}$, and $f\colon\partial c_k\to\Free C$, we have $\varpi_C(f)\simeq(\Supp(f),s_f)$.
    For every $b=(\partial c_k\xactto[\beta_b]B_b)\in\mathscr B_k$, the map $h\mapsto\Free(h)\circ\beta_b$ defines an equivalence $C(B_b)\xrightarrow{\simeq}\fib_b(\varpi_C)$, natural in $(b,C)\in\mathscr B_k^{\op}\times\Cpd_{k-1}$.
  \item\ilb{item:mola-boundary-supports-generator-fibres-profile}
    For every $0\leq k\leq n$, $X\in\Cpd_n$, and $b\in\mathscr B_k$, there is a canonical equivalence
    \[
      X(\At b)\xrightarrow{\ \simeq\ }\fib_b\bigl(\Gen_k^{\partial}(X)\bigr),
    \]
    natural in $(b,X)\in\mathscr B_k^{\op}\times\Cpd_n$.
    For $k\geq1$, this is the mapping-space pullback
    \[
      X(\At b)\simeq X_{<k}(B_b)\mathop{\times}_{R_k(X_{<k})}\Gen_k(X)
    \]
    from \lk{lemma.2.1.3}{Lemma\nobreakspace 2.1.3\null }. For $k=0$, $X(\At\varnothing)\simeq\Gen_0(X)$.
\end{enumerate}
\end{lemma}
\begin{proof}[prf:mola-boundary-supports]
\emph{Assertion~\lk{section*.288}{\textup{{\textup  {(i)}}\null }}.}
This is \lk{section*.271}{Proposition\nobreakspace 3.1.19\null \nobreakspace\textup{{\textup  {(iii)}}\null }}, with the pointwise formula of \lk{section*.269}{Proposition\nobreakspace 3.1.19\null \nobreakspace\textup{{\textup  {(i)}}\null }} at $D=\partial c_k$.

\emph{Assertion~\lk{section*.289}{\textup{{\textup  {(ii)}}\null }}.}
When $k=0$, \lk{lemma.3.1.18}{Lemma\nobreakspace 3.1.18\null }, \lk{definition.3.3.1}{Definition\nobreakspace 3.3.1\null }, and \lk{lemma.2.1.7}{Lemma\nobreakspace 2.1.7\null } give $X(\At\varnothing)\simeq\Map_{\Cpd_0}(\ast,X_{\leq0})\simeq\Gen_0(X)$.
For $1\leq k\leq n$, the tautological natural transformation $\beta\colon\const(\partial c_k)\Rightarrow\Free\circ e_k$ on $\mathscr B_k=(\partial\Mol_k)^{\simeq}$ defines a coherent functor $q\colon\mathscr B_k\to\Cpd_k$, $b\mapsto q_b=(e_k(b),\ast,\beta_b)$, coinciding with $\Gen\At_k$ of \lk{construction.3.3.8}{Construction\nobreakspace 3.3.8\null } because $\Free\circ q$ computes the cobase-change pushout $B_b\amalg_{\partial c_k}c_k$ representing $\At|_{\mathscr B_k}$ (\lk{definition.3.3.1}{Definition\nobreakspace 3.3.1\null }, \lk{theorem.3.3.3}{Theorem\nobreakspace 3.3.3\null }, \lk{theorem.2.6.2}{Theorem\nobreakspace 2.6.2\null }).
Writing the fibre over $b\in\mathscr B_k$ functorially in $b\in\mathscr B_k^{\op}$ as pullback along the contravariant undercategory functor $b\mapsto((\mathscr B_k)_{b/}\to\mathscr B_k)$ in $\Fun(\mathscr B_k^{\op},\Spa_{/\mathscr B_k})$ (with $(\mathscr B_k)_{b/}\simeq\ast$), the truncation adjunction of \lk{lemma.2.1.7}{Lemma\nobreakspace 2.1.7\null }, the mapping-space pullback \lk{lemma.2.1.3}{Lemma\nobreakspace 2.1.3\null } (\lk{equation.2.1}{Equation\nobreakspace 2.1\null }), and~\lk{section*.288}{\textup{{\textup  {(i)}}\null }} with pullback pasting yield
\begin{equations*}[rL]
  X(\At b)
  &\;\simeq\;\Map_{\Cpd_k}(q_b,X_{\leq k})
   \;\simeq\;\Map_{\Cpd_{k-1}}\bigl(e_k(b),X_{<k}\bigr)\mathop{\times}_{R_k(X_{<k})}\Gen_k(X)\\
  &\;\simeq\;\bigl((\mathscr B_k)_{b/}\times_{\mathscr B_k}R_k(X_{<k})\bigr)\mathop{\times}_{R_k(X_{<k})}\Gen_k(X)
   \;\simeq\;(\mathscr B_k)_{b/}\times_{\mathscr B_k}\Gen_k(X)
   \;\simeq\;\fib_b\bigl(\Gen_k^{\partial}(X)\bigr),
\end{equations*}
naturally in $(b,X)\in\mathscr B_k^{\op}\times\Cpd_n$.
\end{proof}

\needspace{8\baselineskip}
\begin{lemma}[Space-indexed familial gluing]
\label{lem:mola-familial-gluing}
Let $A$ be a small $\infty$-category, let $B$ be a small space ($\infty$-groupoid), let $E\colon B\to\PSh(A)$ be a functor, and let $R\colon\PSh(A)\to\Spa$ be equipped with a natural transformation $p\colon R\Rightarrow\const_{\PSh(A)}(B)$ in $\Fun(\PSh(A),\Spa)$ and a natural equivalence
\[
  \phi_{b,X}\colon\Map_{\PSh(A)}(E_b,X)\xrightarrow{\ \simeq\ }\fib_b\bigl(p_X\colon R(X)\to B\bigr)
\]
in $(b,X)\in B^{\op}\times\PSh(A)$.
For each $b\in B$, let $\eta_b\in R(E_b)$ be the image of $\phi_{b,E_b}(\id_{E_b})\in\fib_b(p_{E_b})$ under the projection $\fib_b(p_{E_b})\to R(E_b)$.
Form the comma $\infty$-category
\[
  \mathcal G_R:=\PSh(A)\mathop{\times}_{R,\,\Spa,\,\ev_1}\Fun([1],\Spa)
\]
of triples $(X\in\PSh(A),\,U\in\Spa,\,u\colon U\to R(X))$, and let $C\subseteq\mathcal G_R$ be the full subcategory spanned by the objects $(\yo_A(a),\varnothing,!)$ ($a\in A$) and $(E_b,\ast,\eta_b)$ ($b\in B$).
Then:
\begin{enumerate}[label=\textup{(\roman*)}]
  \item\ilb{item:mola-familial-gluing-collage}
    There are canonical fully faithful functors $i\colon A\hookrightarrow C$ and $q\colon B\hookrightarrow C$ with $i(a)\simeq(\yo_A(a),\varnothing,!)$ and $q(b)\simeq(E_b,\ast,\eta_b)$ and canonical equivalences
    \[
      \Map_{\mathcal G_R}\bigl(i(a),(X,U,u)\bigr)\;\simeq\;X(a),
      \qquad
      \Map_{\mathcal G_R}\bigl(q(b),(X,U,u)\bigr)\;\simeq\;\fib_b\bigl(p_X\circ u\colon U\to B\bigr),
    \]
    natural in $(a,(X,U,u))\in A^{\op}\times\mathcal G_R$ and $(b,(X,U,u))\in B^{\op}\times\mathcal G_R$, respectively.
    In particular, $\Map_C(i(a),q(b))\simeq E_b(a)$, $\Map_C(q(b),i(a))=\varnothing$ (so $i(A)\subseteq C$ is a sieve), and $C$ is essentially small.
  \item\ilb{item:mola-familial-gluing-equiv}
    The restricted Yoneda functor
    \[
      N_C\colon\mathcal G_R\xrightarrow{\ \simeq\ }\PSh(C),
      \qquad
      N_C(X,U,u)(c)=\Map_{\mathcal G_R}\bigl(c,(X,U,u)\bigr),
    \]
    is an equivalence of $\infty$-categories over $\PSh(A)$ (intertwining the projection $(X,U,u)\mapsto X$ with restriction $i^*\colon\PSh(C)\to\PSh(A)$), whose inverse carries $\yo_C(i(a))$ to $i(a)$ and $\yo_C(q(b))$ to $q(b)$.
\end{enumerate}
\end{lemma}
\begin{proof}[prf:mola-familial-gluing]
In $\Fun([1],\Spa)$, the mapping space between morphisms $u_1\colon U_1\to V_1$ and $u_2\colon U_2\to V_2$ is the pullback $\Map_{\Spa}(U_1,U_2)\times_{\Map_{\Spa}(U_1,V_2)}\Map_{\Spa}(V_1,V_2)$.
Taking the pullback along $R\colon\PSh(A)\to\Spa$ therefore yields, for all $(X_1,U_1,u_1),(X_2,U_2,u_2)\in\mathcal G_R$, the natural pullback formula
\begin{equation}\label{eq:mola-gluing-comma-maps}
  \Map_{\mathcal G_R}\bigl((X_1,U_1,u_1),(X_2,U_2,u_2)\bigr)
  \;\simeq\;
  \Map_{\PSh(A)}(X_1,X_2)\mathop{\times}_{\Map_{\Spa}(U_1,R(X_2))}\Map_{\Spa}(U_1,U_2),
\end{equation}
where the left map to the base sends $\varphi\mapsto R(\varphi)\circ u_1$ and the right arrow is postcomposition with $u_2$.
In particular, $\mathcal G_R$ is locally small.

\emph{Assertion~\lk{section*.291}{\textup{{\textup  {(i)}}\null }}.}
First construct $i\colon A\to\mathcal G_R$ coherently as $i:=\mathrm{incl}\circ \yo_A$, where $\mathrm{incl}\colon\PSh(A)\to\mathcal G_R$, $X\mapsto(X,\varnothing,!)$, is left adjoint to the first projection $\mathrm{pr}_1\colon\mathcal G_R\to\PSh(A)$ (by~\lk{equation.3.1}{Equation\nobreakspace 3.1\null } and $\Map_{\Spa}(\varnothing,-)\simeq\ast$).
The adjunction and the Yoneda lemma (\cite[{Proposition~8.3.1.3, \href{https://kerodon.net/tag/03M5}{Tag\nobreakspace 03M5}}]{Lur18}, \cite[{Proposition~8.4.2.5, \href{https://kerodon.net/tag/03W6}{Tag\nobreakspace 03W6}}]{Lur18}) give
\[
  \Map_{\mathcal G_R}\bigl(i(a),(X,U,u)\bigr)\;\simeq\;\Map_{\PSh(A)}\bigl(\yo_A(a),X\bigr)\;\simeq\;X(a),
\]
naturally in $(a,(X,U,u))\in A^{\op}\times\mathcal G_R$, and evaluating at $(X,U,u)=i(a')$ exhibits $i\colon A\hookrightarrow C$ as fully faithful (as $\mathrm{pr}_1\circ\mathrm{incl}\simeq\id_{\PSh(A)}$).

Next construct $q\colon B\to\mathcal G_R$ coherently.
Define $\Pi\colon\mathcal G_R\to\Spa_{/B}\simeq\PSh(B)$ by $(X,U,u)\mapsto(p_X\circ u\colon U\to B)$ followed by straightening (\lk{proposition.A.1.2}{Proposition\nobreakspace A.1.2\null }), with transpose $\widetilde\Pi\colon B^{\op}\to\Fun(\mathcal G_R,\Spa)$, $\widetilde\Pi(b)(X,U,u)\simeq\fib_b(p_X\circ u)$.
Fix $b\in B$, and set $q_0(b):=(E_b,\ast,\eta_b)\in\mathcal G_R$.
Since $\Map_{\Spa}(\ast,-)\simeq(-)$, by naturality of $\phi_{b,-}$ and $p_{(-)}$ in $X$ the map $h\mapsto R(h)(\eta_b)$ coincides with the composite $\Map_{\PSh(A)}(E_b,X)\xrightarrow{\phi_{b,X}}\fib_b(p_X)\to R(X)$ (the Yoneda lemma on the locally small $\infty$-category $\PSh(A)$, applied in a larger universe, identifies both natural transformations $\Map_{\PSh(A)}(E_b,-)\Rightarrow R(-)$ by their common value $\eta_b$ at $\id_{E_b}$).
Hence~\lk{equation.3.1}{Equation\nobreakspace 3.1\null } and pullback pasting yield
\[
  \Map_{\mathcal G_R}\bigl(q_0(b),(X,U,u)\bigr)
  \;\simeq\;
  \bigl(\ast_b\times_B R(X)\bigr)\mathop{\times}_{R(X)}U
  \;\simeq\;
  \ast_b\times_B U
  \;=\;
  \fib_b\bigl(p_X\circ u\colon U\to B\bigr)
  \;\simeq\;
  \widetilde\Pi(b)(X,U,u),
\]
naturally in $(X,U,u)\in\mathcal G_R$.
Thus every functor $\widetilde\Pi(b)\colon\mathcal G_R\to\Spa$ is corepresented by $q_0(b)$.
Because $\mathcal G_R$ is locally small, full faithfulness of the contravariant Yoneda embedding $\mathcal G_R^{\op}\hookrightarrow\Fun(\mathcal G_R,\Spa)$ (\cite[{Theorem~8.3.3.13, \href{https://kerodon.net/tag/03NJ}{Tag\nobreakspace 03NJ}}]{Lur18}) factors $\widetilde\Pi$ uniquely up to contractible choice through a coherent functor $q\colon B\to\mathcal G_R$ with $q(b)\simeq(E_b,\ast,\eta_b)$ and canonical equivalences
\[
  \Map_{\mathcal G_R}\bigl(q(b),(X,U,u)\bigr)
  \;\simeq\;
  \fib_b\bigl(p_X\circ u\colon U\to B\bigr)
  \;\simeq\;
  \Map_{\PSh(B)}\bigl(\yo_B(b),\Pi(X,U,u)\bigr)
\]
natural in $(b,(X,U,u))\in B^{\op}\times\mathcal G_R$.

To verify that the functor $q\colon B\to C\subseteq\mathcal G_R$ is fully faithful, fix $b'\in B$; evaluating the preceding natural equivalence at $(X,U,u)=q(b')$ sends $\id_{q(b')}$ to a morphism $\alpha_{b'}\colon \yo_B(b')\to\Pi(q(b'))$ in $\PSh(B)\simeq\Spa_{/B}$ whose underlying map in $\Spa$ is $\ast\to\ast$, hence an equivalence.
By conservativity of $\Spa_{/B}\to\Spa$, $\alpha_{b'}$ is an equivalence in $\PSh(B)$.
Consequently, for all $b,b'\in B$, the functorial action
\begin{equations*}[rL]
  q_{b,b'}\colon\Map_B(b,b')
  &\xrightarrow[\ \simeq\ ]{\yo_B}
  \Map_{\PSh(B)}\bigl(\yo_B(b),\yo_B(b')\bigr)\\
  &\xrightarrow[\ \simeq\ ]{(\alpha_{b'})_*}
  \Map_{\PSh(B)}\bigl(\yo_B(b),\Pi(q(b'))\bigr)
  \;\simeq\;
  \Map_{\mathcal G_R}\bigl(q(b),q(b')\bigr)
\end{equations*}
is an equivalence, so $q\colon B\hookrightarrow C$ is fully faithful.
The projection $\mathrm{pr}_1$ has a right adjoint $r(X)=(X,R(X),\id_{R(X)})$.
Naturally in $b$ and $X$,
\[
  \Map(\mathrm{pr}_1q(b),X)\simeq\Map_{\mathcal G_R}(q(b),r(X))
  \simeq\fib_b(p_X)\simeq\Map(E_b,X).
\]
Yoneda gives $\mathrm{pr}_1\circ q\simeq E$, so $\Map_C(i(a),q(b))\simeq E_b(a)$ naturally in $a$ and $b$.
The equivalence $\Map_C(q(b),i(a))\simeq\fib_b(\varnothing\to B)=\varnothing$ shows $i(A)\subseteq C$ is a sieve.
Since $A$ and $B$ are small and $\mathcal G_R$ is locally small, $C$ is essentially small.

\emph{Assertion~\lk{section*.292}{\textup{{\textup  {(ii)}}\null }}.}
We first verify that $\mathcal G_R$ admits small colimits and that every object of $C$ is completely compact in $\mathcal G_R$.
Let $K$ be a small simplicial set and let $D=(X_\bullet,U_\bullet,u_\bullet)\colon K\to\mathcal G_R$ be a diagram; replacing $K$ by a categorically equivalent small $\infty$-category if necessary, assume $K$ is a small $\infty$-category.
Choose a colimit cone $\overline X\colon K^{\triangleright}\to\PSh(A)$ extending $X_\bullet$ with cone point $X=\colim_K X_\alpha$, and let $\overline U:=j_!U_\bullet\colon K^{\triangleright}\to\Spa$ be the left Kan extension of $U_\bullet$ along the full inclusion $j\colon K\hookrightarrow K^{\triangleright}$ (\cite[{Proposition~7.3.5.1, \href{https://kerodon.net/tag/0300}{Tag\nobreakspace 0300}}]{Lur18}, \cite[{Proposition~7.3.2.6, \href{https://kerodon.net/tag/02YU}{Tag\nobreakspace 02YU}}]{Lur18}, \cite[{Corollary~7.3.2.8, \href{https://kerodon.net/tag/02YW}{Tag\nobreakspace 02YW}}]{Lur18}, \cite[{Corollary~7.3.6.3, \href{https://kerodon.net/tag/030B}{Tag\nobreakspace 030B}}]{Lur18}), which satisfies $j^*\overline U\simeq U_\bullet$ and is a colimit cone with cone point $U=\colim_K U_\alpha$.
Under $j_!\dashv j^*$, the morphism $u_\bullet\colon U_\bullet\Rightarrow R\circ X_\bullet=j^*(R\circ\overline X)$ in $\Fun(K,\Spa)$ transposes to a morphism $\overline u\colon\overline U\Rightarrow R\circ\overline X$ in $\Fun(K^{\triangleright},\Spa)$, yielding a cone $\overline D=(\overline X,\overline u)\colon K^{\triangleright}\to\mathcal G_R$ extending $D$ with cone point $(X,U,u)$.
For every $(Y,V,v)\in\mathcal G_R$, applying~\lk{equation.3.1}{Equation\nobreakspace 3.1\null } and the commutativity of limits with pullbacks (dual of \cite[{Variant~7.3.8.5, \href{https://kerodon.net/tag/06AZ}{Tag\nobreakspace 06AZ}}]{Lur18}) gives
\[
  \Map_{\mathcal G_R}\bigl((X,U,u),(Y,V,v)\bigr)
  \;\simeq\;
  \lim_{K^{\op}}\Map_{\mathcal G_R}\bigl((X_\alpha,U_\alpha,u_\alpha),(Y,V,v)\bigr),
\]
so $\overline D$ is a colimit diagram in $\mathcal G_R$.
Moreover, postcomposing $\overline u\colon\overline U\Rightarrow R\circ\overline X$ with $p_{\overline X}\colon R\circ\overline X\Rightarrow\const_{K^{\triangleright}}(B)$ gives a morphism $\overline U\Rightarrow\const_{K^{\triangleright}}(B)$ in $\Fun(K^{\triangleright},\Spa)$ exhibiting $(p_X\circ u\colon U\to B)$ as the colimit in $\Spa_{/B}$ of $(p_{X_\alpha}\circ u_\alpha\colon U_\alpha\to B)$ (\cite[{Proposition~7.1.4.26, \href{https://kerodon.net/tag/02KB}{Tag\nobreakspace 02KB}}]{Lur18}, \cite[{Corollary~7.1.4.27, \href{https://kerodon.net/tag/02KC}{Tag\nobreakspace 02KC}}]{Lur18}).

By~\lk{section*.291}{\textup{{\textup  {(i)}}\null }}, for every $a\in A$ we have
\[
  \Map_{\mathcal G_R}\bigl(i(a),\colim_K D\bigr)
  \;\simeq\;
  (\colim_K X_\alpha)(a)
  \;\simeq\;
  \colim_K X_\alpha(a)
  \;\simeq\;
  \colim_K\Map_{\mathcal G_R}\bigl(i(a),D\bigr)
\]
\cite[{Proposition~7.1.8.2, \href{https://kerodon.net/tag/05QG}{Tag\nobreakspace 05QG}}]{Lur18}, and for every $b\in B$, universality of colimits in $\Spa$ \cite[{Corollary~7.7.3.23, \href{https://kerodon.net/tag/05V5}{Tag\nobreakspace 05V5}}]{Lur18} gives
\[
  \Map_{\mathcal G_R}\bigl(q(b),\colim_K D\bigr)
  \;\simeq\;
  \fib_b\bigl(\colim_K U_\alpha\to B\bigr)
  \;\simeq\;
  \colim_K\fib_b\bigl(U_\alpha\to B\bigr)
  \;\simeq\;
  \colim_K\Map_{\mathcal G_R}\bigl(q(b),D\bigr).
\]
Hence every object of $C$ is completely compact in $\mathcal G_R$.

Next, $N_C\colon\mathcal G_R\to\PSh(C)$ is conservative: if $(\varphi,\psi)\colon(X_1,U_1,u_1)\to(X_2,U_2,u_2)$ induces an equivalence $N_C(\varphi,\psi)$, then~\lk{section*.291}{\textup{{\textup  {(i)}}\null }} implies that $\varphi(a)$ is an equivalence for every $a\in A$ (so $\varphi\colon X_1\xrightarrow{\simeq}X_2$ in $\PSh(A)$) and $\fib_b(\psi)$ is an equivalence for every $b\in B$ (so $\psi\colon U_1\xrightarrow{\simeq}U_2$ in $\Spa$ by \cite[{Corollary~5.1.6.4, \href{https://kerodon.net/tag/01VE}{Tag\nobreakspace 01VE}}]{Lur18}); since $\varphi$ and $\psi$ (and hence $R(\varphi)$) are equivalences, $(\varphi,\psi)$ is an equivalence in $\mathcal G_R=\PSh(A)\times_{R,\Spa,\ev_1}\Fun([1],\Spa)$.

Choose a small $\infty$-category $C_0$ and an equivalence $e\colon C_0\xrightarrow{\simeq}C$.
Since $\mathcal G_R$ is locally small and admits small colimits, $C_0\xrightarrow{e}C\hookrightarrow\mathcal G_R$ extends along $\yo_{C_0}$ to a colimit-preserving functor $L_{C_0}\colon\PSh(C_0)\to\mathcal G_R$ \cite[{Theorem~8.4.0.3, \href{https://kerodon.net/tag/03W9}{Tag\nobreakspace 03W9}}]{Lur18}, which is fully faithful because every object of $C$ is completely compact \cite[{Lemma~8.4.8.8, \href{https://kerodon.net/tag/03X1}{Tag\nobreakspace 03X1}}]{Lur18} and left adjoint to $e^*\circ N_C$ \cite[{Proposition~8.4.5.1, \href{https://kerodon.net/tag/03WN}{Tag\nobreakspace 03WN}}]{Lur18}.
Thus $L_C:=L_{C_0}\circ e^*\colon\PSh(C)\to\mathcal G_R$ is a fully faithful left adjoint to $N_C$ sending $\yo_C(c)\mapsto c$.
Since $N_C$ is conservative and the unit $\id\xrightarrow{\simeq}N_C L_C$ is an equivalence, the triangle identity forces the counit $L_C N_C\to\id_{\mathcal G_R}$ to be an equivalence.
Therefore $N_C\colon\mathcal G_R\xrightarrow{\simeq}\PSh(C)$ is an equivalence, and~\lk{section*.291}{\textup{{\textup  {(i)}}\null }} shows $i^*\circ N_C(X,U,u)\simeq X$.
\end{proof}

\begin{remark}[Literature attribution for \lk{lemma.3.3.10}{Lemma\nobreakspace 3.3.10\null }]
\label{rem:mola-familial-gluing-attribution}
\lk{lemma.3.3.10}{Lemma\nobreakspace 3.3.10\null } is a space-indexed $\infty$-categorical adaptation of Carboni--Johnstone gluing; compare \cite[{Theorem~2.1.6 and Remark~2.1.7}]{Hen19} for the $1$-categorical set-indexed gluing criterion and its collage description.
Notice that the indexing space $B$ enters with all its higher homotopy and automorphisms, and no compactness hypothesis on the arities $E_b$ is required.
\end{remark}

\needspace{8\baselineskip}
\begin{theorem}[Computads are presheaves on atoms]
\label{thm:mola-computads-presheaves}
For every $n\geq0$, the full subcategory $\Atom_n\hookrightarrow\Cpd_n$ (\lk{definition.3.3.2}{Definition\nobreakspace 3.3.2\null }) is essentially small and restricted Yoneda
\[
  N_{\Atom_n}\colon\Cpd_n\xrightarrow{\ \simeq\ }\PSh(\Atom_n),
  \qquad
  N_{\Atom_n}(X)(a)=\Map_{\Cpd_n}(a,X),
\]
is an equivalence of $\infty$-categories.
Moreover, for every $0\leq m\leq n$, the empty-generator inclusion $i_{m,n}\colon\Atom_m\hookrightarrow\Atom_n$ is a fully faithful sieve, and under $N_{\Atom_m}$ and $N_{\Atom_n}$ the adjoint triple $\mathrm{incl}\dashv(-)_{\leq m}\dashv\cosk_m$ of \lk{lemma.2.1.7}{Lemma\nobreakspace 2.1.7\null } and \lk{construction.2.1.6}{Construction\nobreakspace 2.1.6\null } corresponds canonically to $i_{m,n,!}\dashv i_{m,n}^*\dashv i_{m,n,*}$ (in particular $N_{\Atom_m}(X_{\leq m})\simeq i_{m,n}^*N_{\Atom_n}(X)$ naturally in $X\in\Cpd_n$ and compatibly under iteration).
\end{theorem}
\begin{proof}[prf:mola-computads-presheaves]
We induct on $n\geq0$.
For $n=0$, $\Cpd_0=\Spa$ (\lk{definition.2.1.2}{Definition\nobreakspace 2.1.2\null }) and by \lk{lemma.3.1.18}{Lemma\nobreakspace 3.1.18\null } and \lk{definition.3.3.1}{Definition\nobreakspace 3.3.1\null } the unique atomic $0$-computad up to equivalence is $\Gen(\At\varnothing)\simeq\ast$; hence $\Atom_0\simeq\ast$ is essentially small and $N_{\Atom_0}(X)=\Map_{\Spa}(\ast,X)\simeq X$ is an equivalence.

Assume the equivalence and essential smallness in dimension $k-1$ ($k\geq1$).
Choose an equivalence $a_k\colon A_{k-1}\xrightarrow{\simeq}\Atom_{k-1}$ with $A_{k-1}$ small.
The space $\mathscr B_k=(\partial\Mol_k)^{\simeq}$ is essentially small (\lk{corollary.3.1.17}{Corollary\nobreakspace 3.1.17\null }), so choose an equivalence $b_k\colon B_k\xrightarrow{\simeq}\mathscr B_k$ with $B_k$ small.
For the arity functor $e_k\colon\mathscr B_k\to\Cpd_{k-1}$ of \lk{section*.271}{Proposition\nobreakspace 3.1.19\null \nobreakspace\textup{{\textup  {(iii)}}\null }}, set
\[
 E_k:=a_k^*\circ N_{\Atom_{k-1}}\circ e_k\circ b_k\colon B_k\to\PSh(A_{k-1}).
\]
By \lk{definition.2.1.2}{Definition\nobreakspace 2.1.2\null } and \lk{section*.271}{Proposition\nobreakspace 3.1.19\null \nobreakspace\textup{{\textup  {(iii)}}\null }}, $\Cpd_k$ identifies with the comma $\infty$-category $\mathcal G_{R_k}$ for $R_k(C)=\Map(\partial c_k,\Free C)$ equipped with $\varpi_C\colon R_k(C)\to\mathscr B_k$ whose fibre over $b=(\partial c_k\xactto[\beta_b]B_b)$ is $\Map_{\Cpd_{k-1}}(e_k(b),C)$ via $h\mapsto\Free(h)\circ\beta_b$.
At $C=e_k(b)$ and $h=\id_{e_k(b)}$, the universal point is $\eta_b=\beta_b\in R_k(e_k(b))$.

Applying \lk{lemma.3.3.10}{Lemma\nobreakspace 3.3.10\null } yields an essentially small full subcategory $C_k\subseteq\Cpd_k$ and an equivalence $N_{C_k}\colon\Cpd_k\xrightarrow{\simeq}\PSh(C_k)$ over $\Cpd_{k-1}$.
The essential image of $C_k$ consists of the following objects up to equivalence.
\begin{itemize}
  \item $i(a)=(a,\varnothing,!)=\mathrm{incl}(a)$ for $a\in\Atom_{k-1}$ (the generating computads of $j$-atoms for $0\leq j\leq k-1$); and
  \item $q(b)=(e_k(b),\ast,\beta_b)\simeq\Gen(\At b)$ for $b\in\mathscr B_k$ (the generating computads of $k$-atoms, \lk{definition.3.3.1}{Definition\nobreakspace 3.3.1\null }, \lk{theorem.2.6.2}{Theorem\nobreakspace 2.6.2\null }).
\end{itemize}
By \lk{definition.3.3.2}{Definition\nobreakspace 3.3.2\null }, the full subcategories $C_k$ and $\Atom_k$ have the same essential image in $\Cpd_k$.
Hence $\Atom_k$ is essentially small and $i_{k-1,k}\colon\Atom_{k-1}\hookrightarrow\Atom_k$ is a fully faithful sieve (\lk{section*.291}{Lemma\nobreakspace 3.3.10\null \nobreakspace\textup{{\textup  {(i)}}\null }}).
The equivalence of full subcategories identifies $N_{C_k}$ with $N_{\Atom_k}$, so $N_{\Atom_k}\colon\Cpd_k\xrightarrow{\simeq}\PSh(\Atom_k)$ is an equivalence (\lk{section*.292}{Lemma\nobreakspace 3.3.10\null \nobreakspace\textup{{\textup  {(ii)}}\null }}).

Finally, for $0\leq m\leq n$ and $a\in\Atom_m$, \lk{lemma.2.1.7}{Lemma\nobreakspace 2.1.7\null } gives $\Map_{\Cpd_n}(i_{m,n}a,X)\simeq\Map_{\Cpd_m}(a,X_{\leq m})$ naturally in $(a,X)$, so $i_{m,n}^*\circ N_{\Atom_n}\simeq N_{\Atom_m}\circ(-)_{\leq m}$, compatibly under iteration.
Since $i_{m,n}\colon\Atom_m\hookrightarrow\Atom_n$ is a composite of sieves, it is a fully faithful sieve, and uniqueness of left and right adjoints identifies $\mathrm{incl}\dashv(-)_{\leq m}\dashv\cosk_m$ with $i_{m,n,!}\dashv i_{m,n}^*\dashv i_{m,n,*}$ (\cite[{Corollary~7.3.6.3, \href{https://kerodon.net/tag/030B}{Tag\nobreakspace 030B}}]{Lur18} and its dual, with existence from \cite[{Proposition~7.3.5.1, \href{https://kerodon.net/tag/0300}{Tag\nobreakspace 0300}}]{Lur18}).
\end{proof}

\begin{lemma}[Atomic computads are completely compact]
\label{lem:mola-atoms-compact}
Let $n\geq0$.
The $\infty$-category $\Atom_n$ is essentially small, and for every $\Gen(A)\in\Atom_n$, the corepresentable functor $X\mapsto X(A)=\Map_{\Cpd_n}(\Gen(A),X)$ on $\Cpd_n$ preserves small colimits.
\end{lemma}
\begin{proof}[prf:mola-atoms-compact]
Essential smallness of $\Atom_n$ is proved in \lk{theorem.3.3.12}{Theorem\nobreakspace 3.3.12\null }.
Under the equivalence $N_{\Atom_n}\colon\Cpd_n\xrightarrow{\simeq}\PSh(\Atom_n)$ of \lk{theorem.3.3.12}{Theorem\nobreakspace 3.3.12\null }, $X\mapsto X(A)$ is evaluation at $\Gen(A)\in\Atom_n$, which preserves all small colimits because colimits in presheaf categories are computed pointwise \cite[{Proposition~7.1.8.2, \href{https://kerodon.net/tag/05QG}{Tag\nobreakspace 05QG}}]{Lur18}.
\end{proof}

\begin{counterexample}[A product of atoms whose $k$-generators vanish]
\label{cex:mola-product-of-atoms}
Let $2\leq k\leq n$, and set $B=\partial(c_k)$ and $B'=\partial(\walkingid^*(\walkingid^*c_{k-2}))$ in $\mathscr B_k=(\partial\Mol_k)^{\simeq}$ (\lk{definition.3.1.10}{Definition\nobreakspace 3.1.10\null }, \lk{section*.278}{Theorem\nobreakspace 3.2.3\null \nobreakspace\textup{{\textup  {(iv)}}\null }}).
Then $\Gen_k(\Gen\At_k(B)\times\Gen\At_k(B'))=\varnothing$, whereas $\Gen_k(\Gen\At_k(B))\times\Gen_k(\Gen\At_k(B'))\simeq\ast$.
\end{counterexample}
\begin{proof}[prf:mola-product-of-atoms]
By \lk{section*.276}{Theorem\nobreakspace 3.2.3\null \nobreakspace\textup{{\textup  {(ii)}}\null }} and \lk{lemma.2.1.9}{Lemma\nobreakspace 2.1.9\null }, $\partial_{k-1}^-(B)\simeq c_{k-1}$ has $\Gen_{k-1}(\partial_{k-1}^-B)\simeq\ast$ (\lk{definition.3.3.1}{Definition\nobreakspace 3.3.1\null }).
On the other hand, $\walkingid\sigma_{k-1}^-=\id_{c_{k-1}}$ (\lk{section*.64}{Proposition\nobreakspace 1.1.28\null \nobreakspace\textup{{\textup  {(iii)}}\null }\nobreakspace\textup{{\textup  {(b)}}\null }}, \lk{section*.91}{Corollary\nobreakspace 1.2.16\null \nobreakspace\textup{{\textup  {(ii)}}\null }}) yields $\partial_{k-1}^-(B')\simeq\walkingid^*c_{k-2}$ (\lk{lemma.3.1.9}{Lemma\nobreakspace 3.1.9\null }), which satisfies $\Gen_{k-1}(\partial_{k-1}^-B')=\varnothing$ (\lk{proposition.3.2.5}{Proposition\nobreakspace 3.2.5\null }).
Hence $B\not\simeq B'$ in $\mathscr B_k$.

Let $j_k\colon\mathscr B_k\hookrightarrow\Atom_n$ be the fully faithful inclusion $d\mapsto q_d=\Gen(\At d)$ produced by the collage induction of \lk{theorem.3.3.12}{Theorem\nobreakspace 3.3.12\null } (\lk{section*.291}{Lemma\nobreakspace 3.3.10\null \nobreakspace\textup{{\textup  {(i)}}\null }}, matching $\Gen\At_k$ via \lk{section*.289}{Lemma\nobreakspace 3.3.9\null \nobreakspace\textup{{\textup  {(ii)}}\null }}).
For every $d\in\mathscr B_k$, full faithfulness of $j_k$ gives $j_k^*N_{\Atom_n}(q_d)\simeq \yo_{\mathscr B_k}(d)$ in $\PSh(\mathscr B_k)\simeq\Spa_{/\mathscr B_k}$, which corresponds to $(\ast\xrightarrow{d}\mathscr B_k)\in\Spa_{/\mathscr B_k}$.
Because $N_{\Atom_n}$ is an equivalence (\lk{theorem.3.3.12}{Theorem\nobreakspace 3.3.12\null }), products in $\PSh(\Atom_n)$ are pointwise (dual of \cite[{Proposition~7.1.8.2, \href{https://kerodon.net/tag/05QG}{Tag\nobreakspace 05QG}}]{Lur18}), and \lk{section*.289}{Lemma\nobreakspace 3.3.9\null \nobreakspace\textup{{\textup  {(ii)}}\null }} identifies $\Gen_k^{\partial}$ with $j_k^*\circ N_{\Atom_n}$ under $\PSh(\mathscr B_k)\simeq\Spa_{/\mathscr B_k}$ (\lk{proposition.A.1.2}{Proposition\nobreakspace A.1.2\null }), we have
\[
  \Gen_k(q_B\times q_{B'})
  \;\simeq\;
  \ast_B\mathop{\times}_{\mathscr B_k}\ast_{B'}
  \;=\;
  \varnothing,
\]
whereas $\Gen_k(q_B)\simeq\ast$ and $\Gen_k(q_{B'})\simeq\ast$, so $\Gen_k(q_B)\times\Gen_k(q_{B'})\simeq\ast$.
\end{proof}

\begin{corollary}[Generators are restriction to a dimension]
\label{cor:mola-generator-restriction}
Let $n\geq0$, let $0\leq k\leq n$, and put $\mathscr B_k=(\partial\Mol_k)^{\simeq}$.
The functor $j_k\colon\mathscr B_k\hookrightarrow\Atom_n$, $b\mapsto\Gen(\At b)$, is fully faithful, and under \lk{theorem.3.3.12}{Theorem\nobreakspace 3.3.12\null } and straightening $\PSh(\mathscr B_k)\simeq\Spa_{/\mathscr B_k}$ (\lk{proposition.A.1.2}{Proposition\nobreakspace A.1.2\null }),
\[
  \Gen_k^{\partial}
  \;\simeq\;
  \Bigl(\Cpd_n\xrightarrow[\ \simeq\ ]{N_{\Atom_n}}\PSh(\Atom_n)\xrightarrow{\ j_k^*\ }\PSh(\mathscr B_k)\simeq\Spa_{/\mathscr B_k}\Bigr).
\]
Consequently:
\begin{enumerate}[label=\textup{(\roman*)}]
  \item\ilb{item:mola-generator-restriction-exact}
    Each $\Gen_k^{\partial}$ preserves all small limits and colimits, and the functors $\{\Gen_k^{\partial}\}_{0\leq k\leq n}$ are jointly conservative.
  \item\ilb{item:mola-generator-restriction-colimit}
    Naturally in $X\in\Cpd_n$, $\Gen_k(X)\simeq\colim_{b\in\mathscr B_k^{\op}}X(\At b)$.
  \item\ilb{item:mola-generator-restriction-limits}
    Each $\Gen_k\colon\Cpd_n\to\Spa$ preserves all small colimits and all weakly contractible small limits, and for all $X,Y\in\Cpd_n$,
    \[
      \Gen_k(X\times Y)\;\simeq\;\Gen_k(X)\mathop{\times}_{\mathscr B_k}\Gen_k(Y).
    \]
    Moreover, $\Gen_k$ preserves all small limits if and only if $\mathscr B_k\simeq\ast$; this holds for $k\leq1$ and fails for $k\geq2$ (where $\Gen_k$ fails to preserve binary products).
\end{enumerate}
\end{corollary}
\begin{proof}[prf:mola-generator-restriction]
For $k=0$, full faithfulness of $j_0\colon\mathscr B_0\simeq\ast\simeq\Atom_0\hookrightarrow\Atom_n$ follows from \lk{lemma.3.1.18}{Lemma\nobreakspace 3.1.18\null } and \lk{theorem.3.3.12}{Theorem\nobreakspace 3.3.12\null }; for $1\leq k\leq n$, the collage functor $q\colon\mathscr B_k\hookrightarrow\Atom_k$ of \lk{section*.291}{Lemma\nobreakspace 3.3.10\null \nobreakspace\textup{{\textup  {(i)}}\null }} agrees with $\Gen\At_k$ (both corepresenting $X\mapsto\fib_b(\Gen_k^{\partial}(X))$ on $\Cpd_k$ by \lk{section*.291}{Lemma\nobreakspace 3.3.10\null \nobreakspace\textup{{\textup  {(i)}}\null }} and \lk{section*.289}{Lemma\nobreakspace 3.3.9\null \nobreakspace\textup{{\textup  {(ii)}}\null }}), so $j_k=i_{k,n}\circ q$ is fully faithful.
The identification $\Gen_k^{\partial}\simeq j_k^*\circ N_{\Atom_n}$ under $\PSh(\mathscr B_k)\simeq\Spa_{/\mathscr B_k}$ is \lk{section*.289}{Lemma\nobreakspace 3.3.9\null \nobreakspace\textup{{\textup  {(ii)}}\null }}.

\emph{Assertion~\lk{section*.297}{\textup{{\textup  {(i)}}\null }}.}
Limits and colimits in presheaf categories are pointwise (\cite[{Proposition~7.1.8.2, \href{https://kerodon.net/tag/05QG}{Tag\nobreakspace 05QG}}]{Lur18} and its dual), so $j_k^*$ preserves all small limits and colimits.
Every object of $\Atom_n$ lies in the essential image of $j_k$ for some $0\leq k\leq n$ (\lk{definition.3.3.2}{Definition\nobreakspace 3.3.2\null }), so $\{j_k^*\}_{0\leq k\leq n}$ is jointly conservative.

\emph{Assertion~\lk{section*.298}{\textup{{\textup  {(ii)}}\null }}.}
Under straightening $\Spa_{/\mathscr B_k}\simeq\PSh(\mathscr B_k)$ (\lk{proposition.A.1.2}{Proposition\nobreakspace A.1.2\null }), the forgetful left adjoint $U\dashv(-)\times\mathscr B_k$ corresponds to $\colim_{\mathscr B_k^{\op}}\dashv\const$, giving $\Gen_k(X)\simeq\colim_{b\in\mathscr B_k^{\op}}X(\At b)$ naturally in $X\in\Cpd_n$ (\lk{section*.3057}{Proposition\nobreakspace A.1.9\null \nobreakspace\textup{{\textup  {(ii)}}\null }}).

\emph{Assertion~\lk{section*.299}{\textup{{\textup  {(iii)}}\null }}.}
The forgetful functor $U\colon\Spa_{/\mathscr B_k}\to\Spa$ preserves all small colimits (\cite[{Proposition~7.1.4.26, \href{https://kerodon.net/tag/02KB}{Tag\nobreakspace 02KB}}]{Lur18}, \cite[{Corollary~7.1.4.27, \href{https://kerodon.net/tag/02KC}{Tag\nobreakspace 02KC}}]{Lur18}).
For any weakly contractible small simplicial set $K$ (so $\abs{K}\simeq\ast$) and diagram $p\colon K\to\Spa_{/\mathscr B_k}$, $\alpha\mapsto(U_\alpha\to\mathscr B_k)$, the limit in $\Spa_{/\mathscr B_k}$ has underlying space
\[
  \Bigl(\lim_K U_\alpha\Bigr)\mathop{\times}_{\lim_K\mathscr B_k}\mathscr B_k
  \;\simeq\;
  \Bigl(\lim_K U_\alpha\Bigr)\mathop{\times}_{\Map_{\Spa}(\abs{K},\mathscr B_k)}\mathscr B_k
  \;\xrightarrow{\ \simeq\ }\;
  \lim_K U_\alpha
\]
because the diagonal $\mathscr B_k\to\Map_{\Spa}(\abs{K},\mathscr B_k)$ is an equivalence; hence $U$ (and therefore $\Gen_k=U\circ\Gen_k^{\partial}$) preserves all weakly contractible small limits.
Products in $\Spa_{/\mathscr B_k}$ are fibre products over $\mathscr B_k$, giving the binary-product formula.
For the terminal computad $1_{\Cpd_n}$, $\Gen_k(1_{\Cpd_n})\simeq\mathscr B_k$, so preserving the empty limit forces $\mathscr B_k\simeq\ast$; conversely, if $\mathscr B_k\simeq\ast$ then $\Spa_{/\mathscr B_k}\simeq\Spa$ and $\Gen_k$ preserves all small limits by~\lk{section*.297}{\textup{{\textup  {(i)}}\null }}.
For $k=0$ and $k=1$, $\partial c_0=\varnothing$ and $\partial c_1=\ast\amalg\ast$ lie in $\Free_0=\Spa$, so \lk{lemma.3.1.18}{Lemma\nobreakspace 3.1.18\null } and \lk{lemma.3.1.9}{Lemma\nobreakspace 3.1.9\null } give $\mathscr B_0\simeq\ast$ and $\mathscr B_1\simeq\ast$.
For $k\geq2$, \lk{counterexample.3.3.14}{Counterexample\nobreakspace 3.3.14\null } shows that $\Gen_k$ does not preserve binary products.
\end{proof}

\begin{proposition}[Profiled generators preserve small limits and colimits]
\label{prop:mola-profiled-generators-exact}
Let $n\geq0$, with the notation of \lk{construction.3.3.8}{Construction\nobreakspace 3.3.8\null }.
For every $0\leq k\leq n$, the profiled generator functor $\Gen_k^{\partial}\colon\Cpd_n\to\Spa_{/(\partial\Mol_k)^{\simeq}}$ preserves all small limits and all small colimits; in particular, for all $X,Y\in\Cpd_n$, the projections induce a natural equivalence
\[
  \Gen_k(X\times Y)\xrightarrow{\ \simeq\ }\Gen_k(X)\mathop{\times}_{(\partial\Mol_k)^{\simeq}}\Gen_k(Y).
\]
Moreover, the family $(\Gen_k^{\partial})_{0\leq k\leq n}$ is jointly conservative.
\end{proposition}
\begin{proof}[prf:mola-profiled-generators-exact]
Exactness and joint conservativity are \lk{section*.297}{Corollary\nobreakspace 3.3.15\null \nobreakspace\textup{{\textup  {(i)}}\null }}. The product formula is \lk{section*.299}{Corollary\nobreakspace 3.3.15\null \nobreakspace\textup{{\textup  {(iii)}}\null }}.
\end{proof}

\begin{proposition}[Generator functors preserve weakly contractible limits but not binary products]
\label{prop:mola-generators-limits}
Let $n\geq0$ and $0\leq k\leq n$.
The functor $\Gen_k\colon\Cpd_n\to\Spa$ preserves all small weakly contractible limits, and all small limits for $k\leq1$.
For $2\leq k\leq n$, $\Gen_k$ does not preserve binary products.
\end{proposition}
\begin{proof}[prf:mola-generators-limits]
This is \lk{section*.299}{Corollary\nobreakspace 3.3.15\null \nobreakspace\textup{{\textup  {(iii)}}\null }}.
\end{proof}

\begin{corollary}[Generators are colimits of atom labellings]
\label{cor:mola-generators-profile-colimit}
Let $n\geq0$.
For every $X\in\Cpd_n$ and every $0\leq k\leq n$, the labelling spaces of \lk{notation.3.1.13}{Notation\nobreakspace 3.1.13\null } give an equivalence
\[
  \Gen_k(X)\simeq\colim_{B\in(\partial\Mol_k)^{\simeq}}X(\At B).
\]
\end{corollary}
\begin{proof}[prf:mola-generators-profile-colimit]
This is \lk{section*.298}{Corollary\nobreakspace 3.3.15\null \nobreakspace\textup{{\textup  {(ii)}}\null }}, using inversion on $(\partial\Mol_k)^{\simeq}$ to identify the indexing space with its opposite.
\end{proof}

\begin{corollary}[Computads and free categories are colimits of their atoms]
\label{cor:mola-atom-density}
Let $n\geq0$.
For every $X\in\Cpd_n$, the maps $\Gen(A)\to X$ indexed by $(\Atom_n)_{/X}$ form colimit cocones, giving the equivalences
\begin{equations*}[rL1rL]
  X&\simeq\colim_{(\Gen(A)\to X)\in(\Atom_n)_{/X}}\Gen(A)
  &&\text{in }\Cpd_n,\\
  \Free X&\simeq\colim_{(\Gen(A)\to X)\in(\Atom_n)_{/X}}A
  &&\text{in }\Catn{n}.
\end{equations*}
In particular, $P\simeq\colim_{(\Atom_n)_{/\Gen(P)}}A$ in $\Catn{n}$ for every $P\in\Mol_n$.
\end{corollary}
\begin{proof}[prf:mola-atom-density]
Choose a small $\infty$-category $S$ and an equivalence $e\colon S\xrightarrow{\simeq}\Atom_n$ (\lk{lemma.3.3.13}{Lemma\nobreakspace 3.3.13\null }, \cite[{Variant~4.9.5.6, \href{https://kerodon.net/tag/03SM}{Tag\nobreakspace 03SM}}]{Lur18}, \cite[{Proposition~4.9.7.7, \href{https://kerodon.net/tag/03TW}{Tag\nobreakspace 03TW}}]{Lur18}), and let $L_S\colon\PSh(S)\xrightarrow{\simeq}\Cpd_n$ be inverse to $e^*\circ N_{\Atom_n}$ (\lk{theorem.3.3.12}{Theorem\nobreakspace 3.3.12\null }), so $L_S\circ \yo\simeq i\circ e$ for the inclusion $i\colon\Atom_n\hookrightarrow\Cpd_n$ and Yoneda $\yo\colon S\hookrightarrow\PSh(S)$.
For $X\in\Cpd_n$ and $F=e^*N_{\Atom_n}(X)\in\PSh(S)$, applying $L_S$ to the canonical colimit $F\simeq\colim_{(s,\,\yo(s)\to F)\in S_{/F}}\yo(s)$ (\cite[{Theorem~8.4.2.1, \href{https://kerodon.net/tag/03W2}{Tag\nobreakspace 03W2}}]{Lur18}, \cite[{Definition~8.4.1.15, \href{https://kerodon.net/tag/03VP}{Tag\nobreakspace 03VP}}]{Lur18}) and transporting along $S_{/F}\simeq(\Atom_n)_{/X}$ yields $X\simeq\colim_{(\Atom_n)_{/X}}\Gen(A)$ in $\Cpd_n$.
Since $\Free$ preserves small colimits (\lk{lemma.2.1.7}{Lemma\nobreakspace 2.1.7\null }), $\Free X\simeq\colim_{(\Atom_n)_{/X}}A$ in $\Catn{n}$; taking $X=\Gen(P)$ gives $P\simeq\colim_{(\Atom_n)_{/\Gen(P)}}A$.
\end{proof}

\begin{definition}[Endpoint-preserving maps of ordinals]
\label{def:mola-active-ordinals}
Let $\Delta^{\Act}$ be the wide subcategory of $\Delta$ consisting of endpoint-preserving monotone maps $f\colon[m]\to[m']$ ($f(0)=0$, $f(m)=m'$).
For every $m\geq0$, let $a_m\colon[1]\to[m]$ be the morphism in $\Delta^{\Act}$ sending $0\mapsto0$ and $1\mapsto m$.
Here $a_0=\walkingid$.
\end{definition}

\needspace{10\baselineskip}
\begin{corollary}[One-dimensional molecules]
\label{cor:mola-one-molecules}
Under $\Delta=\Theta_1\hookrightarrow\Catn{1}$ (\lk{section*.50}{Proposition\nobreakspace 1.1.21\null \nobreakspace\textup{{\textup  {(i)}}\null }}), the assignment $[m]\mapsto([m],a_m)$ (\lk{definition.3.3.20}{Definition\nobreakspace 3.3.20\null }) defines an equivalence of $\infty$-categories
\[
  \Delta^{\Act}\xrightarrow{\ \simeq\ }\Mol_1.
\]
In particular, $\Mol_1$ is a $1$-category with no non-identity automorphisms, and its core satisfies $\Mol_1^{\simeq}\simeq\Map(c_1,\Univ{1})\simeq\N$.
\end{corollary}
\begin{proof}[prf:mola-one-molecules]
In the $1$-category $\Delta^{\Act}$, the object $[1]$ is initial, with unique morphism $a_m\colon[1]\to[m]$ to each $[m]$ ($m\geq0$).
Hence the forgetful functor $(\Delta^{\Act})_{[1]/}\xrightarrow{\cong}\Delta^{\Act}$ is an isomorphism of $1$-categories, whose inverse $[m]\mapsto([m],a_m)$ composes with $(\Delta^{\Act})_{[1]/}\to\Delta_{[1]/}$ and the fully faithful embedding $\Delta=\Theta_1\hookrightarrow\Catn{1}$ (\lk{section*.50}{Proposition\nobreakspace 1.1.21\null \nobreakspace\textup{{\textup  {(i)}}\null }}) to define a functor $\Phi\colon\Delta^{\Act}\to(\Catn{1})_{c_1/}$ sending $[m]\mapsto([m],a_m)$.
For every pair $[m],[m']\in\Delta^{\Act}$, full faithfulness of $\Delta\hookrightarrow\Catn{1}$ (\lk{section*.50}{Proposition\nobreakspace 1.1.21\null \nobreakspace\textup{{\textup  {(i)}}\null }}) and the slice mapping-space formula \cite[{Corollary~4.6.8.18, \href{https://kerodon.net/tag/02R3}{Tag\nobreakspace 02R3}}]{Lur18} identify $\Map_{(\Catn{1})_{c_1/}}(([m],a_m),([m'],a_{m'}))$ with the discrete fibre of $a_m^*\colon\Hom_\Delta([m],[m'])\to\Hom_\Delta([1],[m'])$ over $a_{m'}$, namely $\Hom_{\Delta^{\Act}}([m],[m'])$, so $\Phi$ is fully faithful.

Identity extension and atom formation in dimension one give $([0],a_0)$ and $([1],a_1)$, respectively, since $\Mol_0\simeq\partial\Mol_1\simeq\ast$ (\lk{lemma.3.1.18}{Lemma\nobreakspace 3.1.18\null }, \lk{section*.276}{Theorem\nobreakspace 3.2.3\null \nobreakspace\textup{{\textup  {(ii)}}\null }}, \lk{definition.3.3.1}{Definition\nobreakspace 3.3.1\null }).
By \lk{section*.277}{Theorem\nobreakspace 3.2.3\null \nobreakspace\textup{{\textup  {(iii)}}\null }} and \lk{section*.51}{Proposition\nobreakspace 1.1.21\null \nobreakspace\textup{{\textup  {(ii)}}\null }} with $(q,r)=(m,m+m')$, the $0$-composite of $([m],a_m)$ and $([m'],a_{m'})$ has target $[m]\amalg_{[0]}[m']\simeq[m+m']$.
Its mark is the composite $0\to m\to m+m'$ in $[m+m']$, that is, $a_{m+m'}$.
By induction on $m$, it follows that $([m],a_m)\in\Mol_1$ for every $m\geq0$.
By \lk{theorem.3.3.7}{Theorem\nobreakspace 3.3.7\null }, every object of $\Mol_1$ is equivalent to some $([m],a_m)$.
Hence $\Phi$ restricts to an equivalence $\Delta^{\Act}\xrightarrow{\simeq}\Mol_1$.
The only ordinal automorphisms are identities, so \lk{proposition.3.1.16}{Proposition\nobreakspace 3.1.16\null } gives $\Map(c_1,\Univ{1})\simeq\Mol_1^{\simeq}\simeq\N$.
\end{proof}

\begin{proposition}[Computads form a presheaf $\infty$-topos]
\label{prop:mola-computad-topos}
Let $n\geq0$.
The $\infty$-category $\Cpd_n$ is an $\infty$-topos, whose small limits and colimits are computed atomwise:
\[
  \Bigl(\lim_\lambda X_\lambda\Bigr)(A)\simeq\lim_\lambda X_\lambda(A),
  \qquad
  \Bigl(\colim_\lambda X_\lambda\Bigr)(A)\simeq\colim_\lambda X_\lambda(A)
\]
for every $\Gen(A)\in\Atom_n$.
It is cartesian closed, with internal mapping object given by
\[
  \underline{\Map}(X,Y)(A)\simeq\Map_{\Cpd_n}\bigl(\Gen(A)\times X,Y\bigr).
\]
\end{proposition}
\begin{proof}[prf:mola-computad-topos]
Choose a small $\infty$-category $S\xrightarrow{\simeq}\Atom_n$ (\lk{lemma.3.3.13}{Lemma\nobreakspace 3.3.13\null }, \cite[{Variant~4.9.5.6, \href{https://kerodon.net/tag/03SM}{Tag\nobreakspace 03SM}}]{Lur18}, \cite[{Proposition~4.9.7.7, \href{https://kerodon.net/tag/03TW}{Tag\nobreakspace 03TW}}]{Lur18}), so \lk{theorem.3.3.12}{Theorem\nobreakspace 3.3.12\null } gives $\Cpd_n\simeq\PSh(S)$.
By \cite[{Definition~6.1.0.4}]{Lur09}, $\PSh(S)$ is an $\infty$-topos, hence presentable with pointwise small limits and colimits (\cite[{Theorem~6.1.0.6}]{Lur09}, \cite[{Proposition~7.1.8.2, \href{https://kerodon.net/tag/05QG}{Tag\nobreakspace 05QG}}]{Lur18} and its dual).
Because colimits in $\Spa$ are universal \cite[{Corollary~7.7.3.23, \href{https://kerodon.net/tag/05V5}{Tag\nobreakspace 05V5}}]{Lur18} and limits and colimits in $\PSh(S)$ are pointwise, $(-)\times X\colon\Cpd_n\to\Cpd_n$ preserves small colimits for every $X\in\Cpd_n$, hence admits a right adjoint $\underline{\Map}(X,-)$ \cite[{Theorem~9.5.2.1, \href{https://kerodon.net/tag/06Q5}{Tag\nobreakspace 06Q5}}]{Lur18}, giving $\underline{\Map}(X,Y)(A)\simeq\Map_{\Cpd_n}(\Gen(A)\times X,Y)$.
\end{proof}

\begin{proposition}[Slices of computads are presheaves on atomic occurrences]
\label{prop:mola-computad-slices}
Let $n\geq0$ and $X\in\Cpd_n$.
The slice $(\Atom_n)_{/X}=\Atom_n\times_{\Cpd_n}(\Cpd_n)_{/X}$ is essentially small and there are equivalences
\[
  (\Catn{n})^{\Inert}_{/\Free X}\xleftarrow{\ \simeq\ }(\Cpd_n)_{/X}\simeq\PSh\bigl((\Atom_n)_{/X}\bigr).
\]
For every $f\colon X\to Y$ in $\Cpd_n$, these equivalences intertwine postcomposition $f_!$ on $(\Cpd_n)_{/X}$ with left Kan extension along $(\Atom_n)_{/X}\to(\Atom_n)_{/Y}$, and pullback $f^*$ with restriction along the same functor.
\end{proposition}
\begin{proof}[prf:mola-computad-slices]
Choose a small $\infty$-category $S\xrightarrow{\simeq}\Atom_n$ (\lk{lemma.3.3.13}{Lemma\nobreakspace 3.3.13\null }, \cite[{Variant~4.9.5.6, \href{https://kerodon.net/tag/03SM}{Tag\nobreakspace 03SM}}]{Lur18}, \cite[{Proposition~4.9.7.7, \href{https://kerodon.net/tag/03TW}{Tag\nobreakspace 03TW}}]{Lur18}), so \lk{theorem.3.3.12}{Theorem\nobreakspace 3.3.12\null } gives $\Cpd_n\simeq\PSh(S)$.
For $X\in\PSh(S)$, the projection $p\colon S_{/X}=S\times_{\PSh(S)}\PSh(S)_{/X}\to S$ along Yoneda $\yo\colon S\hookrightarrow\PSh(S)$ is the right fibration classifying $X\colon S^{\op}\to\Spa$, with small fibre $\Map_{\PSh(S)}(\yo(s),X)\simeq X(s)\in\Spa$ over each $s\in S$ (\cite[{Theorem~8.3.3.13, \href{https://kerodon.net/tag/03NJ}{Tag\nobreakspace 03NJ}}]{Lur18}, \cite[{Proposition~8.4.2.5, \href{https://kerodon.net/tag/03W6}{Tag\nobreakspace 03W6}}]{Lur18}, \cite[{Proposition~4.3.6.1, \href{https://kerodon.net/tag/018F}{Tag\nobreakspace 018F}}]{Lur18}, \cite[{Theorem~4.6.4.19, \href{https://kerodon.net/tag/01KU}{Tag\nobreakspace 01KU}}]{Lur18}).
Since $S$ and every fibre are small, $(\Atom_n)_{/X}\simeq S_{/X}$ is locally small with a small set of equivalence classes of objects, hence essentially small \cite[{Proposition~4.9.7.7, \href{https://kerodon.net/tag/03TW}{Tag\nobreakspace 03TW}}]{Lur18}.
Applying \cite[{Corollary~9.8}]{HGN17} (following \cite[{Proposition~9.7}]{HGN17}) yields an equivalence $p_!\colon\PSh(S_{/X})\xrightarrow{\simeq}\PSh(S)_{/X}$ intertwining left Kan extension with postcomposition and restriction with pullback along every $f\colon X\to Y$.
Transporting along $\Cpd_n\simeq\PSh(S)$ and \lk{corollary.2.6.12}{Corollary\nobreakspace 2.6.12\null } yields the displayed equivalences.
\end{proof}

\begin{proposition}[Free categories are realizations of atom presheaves]
\label{prop:mola-free-nerve-realization}
Let $n\geq0$.
Under \lk{theorem.3.3.12}{Theorem\nobreakspace 3.3.12\null }, the adjunction $\Free\dashv U_n$ (\lk{proposition.2.7.2}{Proposition\nobreakspace 2.7.2\null }) is the nerve--realization adjunction associated to the functor $\Atom_n\to\Catn{n}$, $\Gen(A)\mapsto A$: $\Free$ is given by the atom colimit $\Free X\simeq\colim_{(\Atom_n)_{/X}}A$ of \lk{corollary.3.3.19}{Corollary\nobreakspace 3.3.19\null }, and for every $D\in\Catn{n}$ and $\Gen(A)\in\Atom_n$,
\[
  (U_nD)(A)\simeq\Map(A,D).
\]
\end{proposition}
\begin{proof}[prf:mola-free-nerve-realization]
For $D\in\Catn{n}$ and $\Gen(A)\in\Atom_n$, adjunction (\lk{proposition.2.7.2}{Proposition\nobreakspace 2.7.2\null }) gives $(U_nD)(A)=\Map_{\Cpd_n}(\Gen(A),U_nD)\simeq\Map(A,D)$.
The formula $\Free X\simeq\colim_{(\Atom_n)_{/X}}A$ is \lk{corollary.3.3.19}{Corollary\nobreakspace 3.3.19\null }, exhibiting $\Free$ as the unique colimit-preserving extension of $\Atom_n\to\Catn{n}$ along Yoneda \cite[{Theorem~8.4.0.3, \href{https://kerodon.net/tag/03W9}{Tag\nobreakspace 03W9}}]{Lur18}.
\end{proof}

\begin{remark}[Comparison with strict polygraphs]
\label{rem:mola-strict-polygraphs}
The unrestricted presheaf equivalence $\Cpd_n\simeq\PSh(\Atom_n)$ of \lk{theorem.3.3.12}{Theorem\nobreakspace 3.3.12\null } is an $\infty$-categorical phenomenon.
For ordinary strict polygraphs, the attachment functor $R_3^{\mathrm{str}}(X)=\{\text{parallel pairs of }2\text{-arrows in the free strict }2\text{-category on }X\}$ is not familially representable, because it does not preserve pullbacks.
Let $X_S$ be the polygraph with one object, no $1$-generators, and a set $S$ of $2$-generators.
By strict unitality and the Eckmann--Hilton argument, its $2$-arrows are all parallel and form the free commutative monoid $M(S)=\coprod_{m\geq0}S^m/\Sigma_m$, so $R_3^{\mathrm{str}}(X_S)=M(S)^2$.
For $S=\{0,1\}$, the pullback $X_S\times_{X_\ast}X_S$ is $X_{S\times S}$, but the pairs $([(0,0),(1,1)],[\,])$ and $([(0,1),(1,0)],[\,])$ in $M(S\times S)^2$ are distinct and have the same two projections to $M(S)^2$.
Consequently, the $1$-category of strict $n$-polygraphs fails to be locally cartesian closed for every $n\geq3$, and hence cannot be a presheaf topos \cite[{Lemma, Theorem, and following Remark}]{MZ08}.
The categories of positive (non-unital) and source-positive polygraphs are presheaf categories \cite[{Theorem~2.4.8 and Corollary~2.4.9}]{Hen19}.
In \lk{lemma.3.3.10}{Lemma\nobreakspace 3.3.10\null }, the indexing space $\mathscr B_k=(\partial\Mol_k)^{\simeq}$ retains automorphisms, so the attachment formula uses homotopy orbits.
\end{remark}

\section{Generator topology, incidence, and multiplicities}\label{sec:mola-topology}

\begin{lemma}[Faces of identity molecules, atoms, and composites]
\label{lem:mola-faces-constructors}
Let $n\geq1$.
\begin{enumerate}[label=\textup{(\roman*)}]
  \item\ilb{item:mola-faces-constructors-identity-extensions} For $Q\in\Mol_{n-1}$ and $\epsilon\in\{-,+\}$, $\partial_{n-1}^\epsilon(\walkingid^*Q)\simeq Q$ with inert face inclusion $\id_Q\colon Q\inertto\walkingid^*Q$, and $\partial_k^\epsilon(\walkingid^*Q)\simeq\partial_k^\epsilon Q$ for $0\leq k<n-1$ with the same inert face inclusion into $Q$.
  \item\ilb{item:mola-faces-constructors-boundary-atom} For $B\in\partial\Mol_n$, $\partial(\At B)\simeq B$ with inert boundary inclusion the pushout leg $B\inertto\At B$, and for $0\leq k<n$ and $\epsilon\in\{-,+\}$, $\partial_k^\epsilon(\At B)\simeq\partial_k^\epsilon B$ with inert face inclusion the composite $\partial_k^\epsilon B\inertto B\inertto\At B$.
  \item\ilb{item:mola-faces-constructors-binary-composite} For $0\leq i<n$ and a composite $Q\circ_iP\in\Mol_n$ along $R=\partial_i^+P\simeq\partial_i^-Q\in\Mol_i$ (\lk{definition.3.2.4}{Definition\nobreakspace 3.2.4\null }), with inert pushout legs $\bar u\colon P\inertto P\amalg_RQ$, $\bar v\colon Q\inertto P\amalg_RQ$ (\lk{section*.277}{Theorem\nobreakspace 3.2.3\null \nobreakspace\textup{{\textup  {(iii)}}\null }}), and, for each $0\leq k<n$ and $\epsilon\in\{-,+\}$, inert face inclusions $j^\epsilon_{k,P}\colon\partial_k^\epsilon P\inertto P$ and $j^\epsilon_{k,Q}\colon\partial_k^\epsilon Q\inertto Q$:
  \begin{enumerate}[label=\textup{(\alph*)}]
    \item\ilb{item:mola-faces-constructors-composite-above-gluing-dimension} for $i<k<n$ and $\epsilon\in\{-,+\}$,
    \[
      \partial_k^\epsilon(Q\circ_iP)\simeq(\partial_k^\epsilon Q)\circ_i(\partial_k^\epsilon P),
    \]
    glued along $R$, with inert face inclusion $j^\epsilon_{k,P}\amalg_{\id_R}j^\epsilon_{k,Q}\colon\partial_k^\epsilon P\amalg_R\partial_k^\epsilon Q\inertto P\amalg_RQ$;
    \item\ilb{item:mola-faces-constructors-composite-below-gluing-dimension} for $0\leq k\leq i$,
    \[
      \partial_k^-(Q\circ_iP)\simeq\partial_k^-P,
      \qquad
      \partial_k^+(Q\circ_iP)\simeq\partial_k^+Q,
    \]
    with inert face inclusions $\bar u\circ j^-_{k,P}$ and $\bar v\circ j^+_{k,Q}$.
  \end{enumerate}
\end{enumerate}
\end{lemma}
\begin{proof}[prf:mola-faces-constructors]
In~\lk{section*.309}{\textup{{\textup  {(i)}}\null }}, writing $Q=(Q,q)$, \lk{section*.64}{Proposition\nobreakspace 1.1.28\null \nobreakspace\textup{{\textup  {(iii)}}\null }\nobreakspace\textup{{\textup  {(b)}}\null }} gives $(q\circ\walkingid)\sigma_{n-1}^\epsilon=q=\id_Q\circ q$ and $(q\circ\walkingid)\sigma_k^\epsilon=q\sigma_k^\epsilon$ for $0\leq k<n-1$, so \lk{lemma.3.1.5}{Lemma\nobreakspace 3.1.5\null } gives both identifications and their inert face inclusions.
In~\lk{section*.310}{\textup{{\textup  {(ii)}}\null }}, by \lk{theorem.3.3.3}{Theorem\nobreakspace 3.3.3\null }, the pushout leg $\mathrm{in}_B\colon B\inertto\At B$ is inert and exhibits the unit equivalence $B\xrightarrow{\simeq}\partial(\At B)$, so $\partial(\At B)\simeq B$ with inert leg $\mathrm{in}_B$.
Write $B=(B,\beta)$ and let $\sigma_k^\epsilon\colon c_k\to\partial c_n$ be the structure map of \lk{notation.1.1.26}{Notation\nobreakspace 1.1.26\null }, so that $\partial_k^\epsilon B=(\sigma_k^\epsilon)^!B$.
By the pushout of \lk{definition.3.3.1}{Definition\nobreakspace 3.3.1\null }, the mark $a_\beta\colon c_n\actto\At B$ satisfies $a_\beta|_{\partial c_n}\circ\sigma_k^\epsilon\simeq\mathrm{in}_B\circ\beta\circ\sigma_k^\epsilon$.
Postcomposing the support of $\beta\circ\sigma_k^\epsilon$ with the inert functor $\mathrm{in}_B$ (\lk{section*.102}{Lemma\nobreakspace 1.3.5\null \nobreakspace\textup{{\textup  {(ii)}}\null }}) identifies $\partial_k^\epsilon(\At B)\simeq\partial_k^\epsilon B$ with inert face inclusion $\partial_k^\epsilon B\inertto B\xinertto[\mathrm{in}_B]\At B$.

For~\lk{section*.311}{\textup{{\textup  {(iii)}}\null }}, write $p\colon c_n\actto P$, $q\colon c_n\actto Q$, and $r\colon c_i\actto R$ for the marks of $P,Q,R$, and for each $0\leq k<n$ and $\epsilon\in\{-,+\}$ write $p^\epsilon\colon c_k\actto\partial_k^\epsilon P$ and $q^\epsilon\colon c_k\actto\partial_k^\epsilon Q$ for the marks of $\partial_k^\epsilon P$ and $\partial_k^\epsilon Q$ with inert face inclusions $j^\epsilon_{k,P}\colon\partial_k^\epsilon P\inertto P$ and $j^\epsilon_{k,Q}\colon\partial_k^\epsilon Q\inertto Q$.
In~\lk{section*.312}{\textup{{\textup  {(iii)}}\null }\nobreakspace \textup{{\textup  {(a)}}\null }}, let $i<k<n$ and $\epsilon\in\{-,+\}$.
By \lk{section*.63}{Proposition\nobreakspace 1.1.28\null \nobreakspace\textup{{\textup  {(iii)}}\null }\nobreakspace\textup{{\textup  {(a)}}\null }}, $\sigma_k^\epsilon\sigma_i^+=\sigma_i^+$ and $\sigma_k^\epsilon\sigma_i^-=\sigma_i^-$, so \lk{lemma.3.1.11}{Lemma\nobreakspace 3.1.11\null } identifies $R$ as the common $i$-face of $\partial_k^\epsilon P$ and $\partial_k^\epsilon Q$ with inert maps $R\inertto\partial_k^\epsilon P$ and $R\inertto\partial_k^\epsilon Q$ over $P$ and $Q$.
Under $\Free\colon\Cpd_n\xrightarrow{\simeq}(\Free_n)^{\Inert}$ (\lk{theorem.2.6.2}{Theorem\nobreakspace 2.6.2\null }), these inert functors lift to a morphism of spans in $\Cpd_n$, whose induced map on pushouts realizes $j^\epsilon_{k,P}\amalg_{\id_R}j^\epsilon_{k,Q}\colon\partial_k^\epsilon P\amalg_R\partial_k^\epsilon Q\inertto P\amalg_RQ$ (\lk{lemma.2.1.7}{Lemma\nobreakspace 2.1.7\null }), which is therefore inert.
By \lk{section*.65}{Proposition\nobreakspace 1.1.28\null \nobreakspace\textup{{\textup  {(iii)}}\null }\nobreakspace\textup{{\textup  {(c)}}\null }}, $\nabla_{i,n}\sigma_k^\epsilon=(\sigma_k^\epsilon\amalg_{c_i}\sigma_k^\epsilon)\nabla_{i,k}$, so
\[
  \bigl(j^\epsilon_{k,P}\mathop{\amalg}_{\id_R}j^\epsilon_{k,Q}\bigr)\circ(p^\epsilon\amalg_rq^\epsilon)\circ\nabla_{i,k}\simeq(p\amalg_rq)\circ\nabla_{i,n}\circ\sigma_k^\epsilon
\]
with $(p^\epsilon\amalg_rq^\epsilon)\circ\nabla_{i,k}\in\Act$; \lk{lemma.3.1.5}{Lemma\nobreakspace 3.1.5\null } gives~\lk{section*.312}{\textup{{\textup  {(iii)}}\null }\nobreakspace \textup{{\textup  {(a)}}\null }}.

In~\lk{section*.313}{\textup{{\textup  {(iii)}}\null }\nobreakspace \textup{{\textup  {(b)}}\null }}, let $0\leq k\leq i$.
By \lk{proposition.1.1.28}{Proposition\nobreakspace 1.1.28\null }\lk{section*.63}{\textup{{\textup  {(iii)}}\null }\nobreakspace \textup{{\textup  {(a)}}\null }}, \lk{section*.65}{\textup{{\textup  {(iii)}}\null }\nobreakspace \textup{{\textup  {(c)}}\null }}, $\nabla_{i,n}\sigma_k^-=\mathrm{in}_1\sigma_k^-$ and $\nabla_{i,n}\sigma_k^+=\mathrm{in}_2\sigma_k^+$, so $((p\amalg_rq)\circ\nabla_{i,n})\sigma_k^-\simeq\bar u\circ(p\sigma_k^-)$ and $((p\amalg_rq)\circ\nabla_{i,n})\sigma_k^+\simeq\bar v\circ(q\sigma_k^+)$; inertness of $\bar u$ and $\bar v$ (\lk{section*.277}{Theorem\nobreakspace 3.2.3\null \nobreakspace\textup{{\textup  {(iii)}}\null }}) and \lk{section*.102}{Lemma\nobreakspace 1.3.5\null \nobreakspace\textup{{\textup  {(ii)}}\null }} give~\lk{section*.313}{\textup{{\textup  {(iii)}}\null }\nobreakspace \textup{{\textup  {(b)}}\null }}.
\end{proof}

\begin{lemma}[Top generators of a composite are a disjoint union]
\label{lem:mola-top-generators-composite}
Let $n\geq1$, let $0\leq i<n$, and let $Q\circ_iP\in\Mol_n$ be a composite along $R\in\Mol_i$ (\lk{definition.3.2.4}{Definition\nobreakspace 3.2.4\null }).
Then the inert pushout legs induce an equivalence
\[
  \Gen_n(P)\amalg\Gen_n(Q)\xrightarrow{\ \simeq\ }\Gen_n(Q\circ_iP).
\]
\end{lemma}
\begin{proof}[prf:mola-top-generators-composite]
By \lk{section*.277}{Theorem\nobreakspace 3.2.3\null \nobreakspace\textup{{\textup  {(iii)}}\null }}, $\Gen(Q\circ_iP)\simeq\Gen(P)\amalg_{\Gen(R)}\Gen(Q)$.
Since the target $R$ of the $i$-molecule $\partial_i^+P\simeq\partial_i^-Q$ lies in $\Free_i$ and $i<n$, we have $\Gen_n(R)=\varnothing$ (\lk{corollary.2.6.9}{Corollary\nobreakspace 2.6.9\null }, \lk{notation.2.1.4}{Notation\nobreakspace 2.1.4\null }).
Because $\Gen_n$ preserves small colimits (\lk{lemma.2.1.7}{Lemma\nobreakspace 2.1.7\null }), the inert pushout legs induce an equivalence $\Gen_n(P)\amalg\Gen_n(Q)\xrightarrow{\simeq}\Gen_n(Q\circ_iP)$.
\end{proof}

\begin{lemma}[Top generators and weighted degrees of a mark]
\label{lem:mola-top-generator-count}
Let $n\geq1$ and $(P,p)\in\Mol_n$.
Then $\Gen_n(P)$ is a finite discrete space, and for every map $w\colon\Gen_n(P)\to\N$ the weighted degree of \lk{definition.2.4.15}{Definition\nobreakspace 2.4.15\null } satisfies
\[
  \deg_w(p)=\sum_{e\in\Gen_n(P)}w(e).
\]
In particular, $\deg_n(p)=\#\Gen_n(P)$.
\end{lemma}
\begin{proof}[prf:mola-top-generator-count]
Let $\cW\hookrightarrow(\Catn{n})_{c_n/}$ be the replete full subcategory of $(P,p)\in\Mol_n$ such that $\Gen_n(P)$ is finite discrete and $\deg_w(p)=\sum_{e\in\Gen_n(P)}w(e)$ for every $w\colon\Gen_n(P)\to\N$.
We check the three closure conditions of \lk{theorem.3.3.7}{Theorem\nobreakspace 3.3.7\null }.
\begin{enumerate}[label=\textup{(\alph*)}]
  \item For an identity molecule $\walkingid^*(Q,q)$ with $(Q,q)\in\Mol_{n-1}$, $\Gen_n(\walkingid^*Q)=\varnothing$ (\lk{proposition.3.2.5}{Proposition\nobreakspace 3.2.5\null }) and $\deg_w(q\circ\walkingid)=0$ (\lk{section*.184}{Lemma\nobreakspace 2.4.16\null \nobreakspace\textup{{\textup  {(i)}}\null }}).
  \item For an atom $\At(B)=(B\amalg_{\partial c_n}c_n,a_\beta)$, $\Gen_n(\At B)\simeq\ast$ with generator cell $a_\beta$ (\lk{definition.3.3.1}{Definition\nobreakspace 3.3.1\null }), so $\deg_w(a_\beta)=w(\ast)$ (\lk{section*.184}{Lemma\nobreakspace 2.4.16\null \nobreakspace\textup{{\textup  {(i)}}\null }}).
  \item For $Q\circ_iP=(P\amalg_RQ,(p\amalg_rq)\circ\nabla_{i,n})$ along $R\in\Mol_i$ ($0\leq i<n$) with $P,Q\in\cW$, the inert legs $\bar u\colon P\inertto Q\circ_iP$ and $\bar v\colon Q\inertto Q\circ_iP$ induce $\Gen_n(P)\amalg\Gen_n(Q)\xrightarrow{\simeq}\Gen_n(Q\circ_iP)$ (\lk{lemma.3.4.2}{Lemma\nobreakspace 3.4.2\null }), which is finite discrete.
  For $w\colon\Gen_n(Q\circ_iP)\to\N$ with restrictions $w_P=w\circ\Gen_n(\bar u)$ and $w_Q=w\circ\Gen_n(\bar v)$, naturality of $\gamma$ (\lk{definition.2.1.8}{Definition\nobreakspace 2.1.8\null }) and \lk{lemma.2.4.16}{Lemma\nobreakspace 2.4.16\null } give
  \[
    \deg_w\bigl((\bar vq)\circ_i(\bar up)\bigr)=\deg_{w_Q}(q)+\deg_{w_P}(p)=\sum_{e\in\Gen_n(Q\circ_iP)}w(e).
  \]
\end{enumerate}
Hence every $(P,p)\in\Mol_n$ lies in $\cW$ (\lk{theorem.3.3.7}{Theorem\nobreakspace 3.3.7\null }).
Taking $w=1$ gives $\deg_n(p)=\#\Gen_n(P)$.
\end{proof}

\begin{lemma}[The generator support of a top generator is an equivalence or misses generators]
\label{lem:mola-atomic-support-dichotomy}
Let $n\geq1$, let $(P,p)\in\Mol_n$, and let $j_e\colon A_e\inertto P$ be the generator support of a top generator $e\in\Gen_n(P)$ (\lk{notation.3.3.5}{Notation\nobreakspace 3.3.5\null }).
Then one of the following mutually exclusive alternatives holds:
\begin{enumerate}[label=\textup{(\roman*)}]
  \item\ilb{item:mola-atomic-support-dichotomy-atom} $(P,p)$ is an $n$-atom, $j_e\colon A_e\xrightarrow{\simeq}P$ is an equivalence, and $p\simeq\gamma(e)$;
  \item\ilb{item:mola-atomic-support-dichotomy-complement} there exist $1\leq d\leq n$ and a nonempty space $W\in\Spa$ such that $\Gen_d(j_e)$ identifies with the summand inclusion $\Gen_d(A_e)\to\Gen_d(A_e)\amalg W$ and, for every $d<k\leq n$, the map $\Gen_k(j_e)$ is an equivalence.
\end{enumerate}
In particular, if $\Gen(j_e)\colon\Gen(A_e)\xrightarrow{\simeq}\Gen(P)$ is an equivalence, then $(P,p)$ is an $n$-atom with $p\simeq\gamma(e)$.
\end{lemma}
\begin{proof}[prf:mola-atomic-support-dichotomy]
Alternatives~\lk{section*.317}{\textup{{\textup  {(i)}}\null }} and~\lk{section*.318}{\textup{{\textup  {(ii)}}\null }} are mutually exclusive because a summand inclusion $\Gen_d(A_e)\to\Gen_d(A_e)\amalg W$ with $W\neq\varnothing$ is not surjective on $\pi_0$, and therefore cannot be an equivalence.
We induct on the minimum number $N\geq0$ of binary compositions in an inductive presentation of $(P,p)$ built from identity molecules and $n$-atoms under $\circ_i$ (\lk{theorem.3.3.7}{Theorem\nobreakspace 3.3.7\null }).

If $N=0$, then since $e\in\Gen_n(P)\neq\varnothing$, $(P,p)$ is not an identity molecule (\lk{proposition.3.2.5}{Proposition\nobreakspace 3.2.5\null }), so $(P,p)$ is an $n$-atom.
By \lk{definition.3.3.1}{Definition\nobreakspace 3.3.1\null } and \lk{proposition.3.3.4}{Proposition\nobreakspace 3.3.4\null }, we have $\Gen_n(P)\simeq\ast$, $p\simeq\gamma(e)$, and $j_e\colon A_e\xrightarrow{\simeq}P$ is an equivalence; this establishes~\lk{section*.317}{\textup{{\textup  {(i)}}\null }}.

Assume now that $N\geq1$, and write $(P,p)\simeq P_2\circ_iP_1$ for some $0\leq i<n$ along $R=\partial_i^+P_1\simeq\partial_i^-P_2\in\Mol_i$ (\lk{definition.3.2.4}{Definition\nobreakspace 3.2.4\null }), where $P_1$ and $P_2$ have marks $p_1$ and $p_2$ and admit inductive presentations with fewer than $N$ binary compositions.

We first show that each of $P_1$ and $P_2$ has a generator of dimension greater than $i$.
\begin{enumerate}[label=\textup{(\alph*)}]
  \item Suppose that $\Gen_k(P_2)=\varnothing$ for every $i<k\leq n$.
  Iterating \lk{proposition.3.2.5}{Proposition\nobreakspace 3.2.5\null } yields $Q_0\in\Mol_i$ with $P_2\simeq(\walkingid^{n-i})^*Q_0$, and \lk{section*.309}{Lemma\nobreakspace 3.4.1\null \nobreakspace\textup{{\textup  {(i)}}\null }} gives $Q_0\simeq\partial_i^-P_2\simeq R$.
  Hence the pushout along $R$ is $P_1$ with mark $p_1\circ r_{i,n}^+\circ\nabla_{i,n}\simeq p_1$ (\lk{section*.277}{Theorem\nobreakspace 3.2.3\null \nobreakspace\textup{{\textup  {(iii)}}\null }}, \lk{notation.1.1.10}{Notation\nobreakspace 1.1.10\null }, \lk{section*.66}{Proposition\nobreakspace 1.1.28\null \nobreakspace\textup{{\textup  {(iii)}}\null }\nobreakspace\textup{{\textup  {(d)}}\null }}), so $(P,p)\simeq P_1$.
  \item Suppose that $\Gen_k(P_1)=\varnothing$ for every $i<k\leq n$.
  By the same two results, $P_1\simeq(\walkingid^{n-i})^*Q_0$ with $Q_0\simeq\partial_i^+P_1\simeq R$.
  Hence the pushout along $R$ is $P_2$ with mark $p_2\circ r_{i,n}^-\circ\nabla_{i,n}\simeq p_2$, so $(P,p)\simeq P_2$.
\end{enumerate}
Both conclusions contradict the minimality of $N$.

By \lk{lemma.3.4.2}{Lemma\nobreakspace 3.4.2\null }, $\Gen_n(P)\simeq\Gen_n(P_1)\amalg\Gen_n(P_2)$, so $e$ comes from a unique top generator $e_1$ of one of the two factors.
Write $P'$ for this factor, $P''$ for the other one, and $\bar u\colon P'\inertto P$ for the inert pushout leg (\lk{section*.277}{Theorem\nobreakspace 3.2.3\null \nobreakspace\textup{{\textup  {(iii)}}\null }}), and let $j_{e_1}\colon A_{e_1}\inertto P'$ be the generator support of $e_1\in\Gen_n(P')$.
Since $\bar u$ is inert and $\bar u\circ\gamma_{P'}(e_1)\simeq\gamma_P(e)$ (\lk{definition.2.1.8}{Definition\nobreakspace 2.1.8\null }), \lk{section*.102}{Lemma\nobreakspace 1.3.5\null \nobreakspace\textup{{\textup  {(ii)}}\null }} identifies $A_e\simeq A_{e_1}$ and $j_e\simeq\bar u\circ j_{e_1}$.

Let $m$ be the largest integer with $i<m\leq n$ and $\Gen_m(P'')\neq\varnothing$; in particular $m\geq1$.
The target $R$ of the gluing molecule lies in $\Free_i$, so $\Gen_k(R)=\varnothing$ for every $k>i$ (\lk{corollary.2.6.9}{Corollary\nobreakspace 2.6.9\null }, \lk{notation.2.1.4}{Notation\nobreakspace 2.1.4\null }).
Hence the pushout $\Gen(P)\simeq\Gen(P')\amalg_{\Gen(R)}\Gen(P'')$ (\lk{section*.277}{Theorem\nobreakspace 3.2.3\null \nobreakspace\textup{{\textup  {(iii)}}\null }}, \lk{lemma.2.1.7}{Lemma\nobreakspace 2.1.7\null }) yields $\Gen_k(P)\simeq\Gen_k(P')\amalg\Gen_k(P'')$ for every $m\leq k\leq n$.
Thus $\Gen_m(\bar u)$ is the summand inclusion $\Gen_m(P')\to\Gen_m(P')\amalg\Gen_m(P'')$ with $\Gen_m(P'')\neq\varnothing$, and for every $m<k\leq n$, the map $\Gen_k(\bar u)$ is an equivalence.

Applying the induction hypothesis to $j_{e_1}\colon A_{e_1}\inertto P'$ yields two cases:
\begin{enumerate}[label=\textup{(\alph*)}]
  \item If $j_{e_1}$ satisfies~\lk{section*.317}{\textup{{\textup  {(i)}}\null }}, then $j_{e_1}$ is an equivalence, so $j_e\simeq\bar u\circ j_{e_1}$ satisfies~\lk{section*.318}{\textup{{\textup  {(ii)}}\null }} with $d=m$ and $W=\Gen_m(P'')$.
  \item If $j_{e_1}$ satisfies~\lk{section*.318}{\textup{{\textup  {(ii)}}\null }} with dimension $d_1$ and nonempty complement $W_1$, then $j_e\simeq\bar u\circ j_{e_1}$ satisfies~\lk{section*.318}{\textup{{\textup  {(ii)}}\null }} with $(d,W)=(d_1,W_1)$ if $d_1>m$, with $(d,W)=(m,\Gen_m(P''))$ if $m>d_1$, and with $(d,W)=(m,W_1\amalg\Gen_m(P''))$ if $d_1=m$.
\end{enumerate}
This completes the induction.
If $\Gen(j_e)$ is an equivalence, then for every $1\leq d\leq n$, the map $\Gen_d(j_e)$ is an equivalence, so alternative~\lk{section*.318}{\textup{{\textup  {(ii)}}\null }} fails and alternative~\lk{section*.317}{\textup{{\textup  {(i)}}\null }} holds.
\end{proof}

\begin{lemma}[An atom has a contractible space of marks]
\label{lem:mola-unique-atom-mark}
Let $n\geq0$, and let $(A,e_A)\in\Mol_n$ be an $n$-atom (\lk{definition.3.3.1}{Definition\nobreakspace 3.3.1\null }).
Then the subspace $\Map^{\Act}(c_n,A)\subseteq\Map(c_n,A)$ of active functors is contractible, with point $e_A$.
\end{lemma}
\begin{proof}[prf:mola-unique-atom-mark]
For $n=0$, the mark $e_A\colon c_0\to A$ is an equivalence in $\Spa$ (\lk{lemma.3.1.18}{Lemma\nobreakspace 3.1.18\null }), so $A$ is contractible and every map $c_0\to A$ is an equivalence, hence active.
Thus $\Map^{\Act}(c_0,A)=\Map(c_0,A)\simeq\ast$ with point $e_A$.
Assume $n\geq1$.
By \lk{definition.3.3.1}{Definition\nobreakspace 3.3.1\null } and \lk{proposition.3.3.4}{Proposition\nobreakspace 3.3.4\null }, $\Gen_n(A)\simeq\ast$ has a unique generator $e$ satisfying $\gamma(e)\simeq e_A$ and $\Supp(\gamma(e))\xrightarrow{\simeq}A$.
For every active $p\in\Map^{\Act}(c_n,A)$, applying \lk{lemma.3.4.4}{Lemma\nobreakspace 3.4.4\null } to $(A,p)\in\Mol_n$ and $e\in\Gen_n(A)$ gives $p\simeq\gamma(e)\simeq e_A$.
Because $\Map^{\Act}(c_n,A)\subseteq\Map(c_n,A)$ is a union of path components (\lk{section*.84}{Proposition\nobreakspace 1.2.15\null \nobreakspace\textup{{\textup  {(ii)}}\null }}) coinciding with the image of the monomorphism $\gamma_{\Gen(A),n}\colon\Gen_n(A)\hookrightarrow\Map(c_n,A)$ (\lk{proposition.2.5.3}{Proposition\nobreakspace 2.5.3\null }), we obtain $\Map^{\Act}(c_n,A)\simeq\Gen_n(A)\simeq\ast$ at $e_A$.
\end{proof}

\begin{definition}[Inputs, outputs, producers, and consumers]
\label{def:mola-incidence-data}
Let $n\geq1$ and $P\in\Mol_n$.
For every $e\in\Gen_n(P)$, let $j_e\colon A_e=\At(B_e)\inertto P$ be its generator support (\lk{notation.3.3.5}{Notation\nobreakspace 3.3.5\null }).
Write $\operatorname{In}(e),\operatorname{Out}(e)\subseteq\Gen_{n-1}(P)$ for the images (\lk{notation.1.1.3}{Notation\nobreakspace 1.1.3\null }) of $\Gen_{n-1}(\partial_{n-1}^-B_e)$ and $\Gen_{n-1}(\partial_{n-1}^+B_e)$ under $\Gen_{n-1}(j_e)$.
Write $\operatorname{In}(P),\operatorname{Out}(P)\subseteq\Gen_{n-1}(P)$ for the images of $\Gen_{n-1}(\partial_{n-1}^-P)$ and $\Gen_{n-1}(\partial_{n-1}^+P)$.
For $a\in\pi_0\Gen_{n-1}(P)$, a \emph{producer} of $a$ is a generator $e\in\Gen_n(P)$ with $a\in\operatorname{Out}(e)$, or the symbol $-$ when $a\in\operatorname{In}(P)$.
A \emph{consumer} of $a$ is a generator $e\in\Gen_n(P)$ with $a\in\operatorname{In}(e)$, or the symbol $+$ when $a\in\operatorname{Out}(P)$.
The \emph{incidence graph} $\operatorname{Inc}(P)$ is the directed multigraph with vertex set $\Gen_n(P)\amalg\{-,+\}$ and, for each $a\in\pi_0\Gen_{n-1}(P)$, one directed edge from each producer of $a$ to each consumer of $a$.
\end{definition}

\begin{theorem}[Generator topology and incidence]
\label{thm:mola-topology-incidence}
Let $n\geq0$ and $P\in\Mol_n$.
\begin{enumerate}[label=\textup{(\roman*)}]
  \item\ilb{item:mola-topology-incidence-generator} \emph{Generator topology.}
  $\Gen_n(P)$ and, for $n\geq1$, $\Gen_{n-1}(P)$ are finite discrete spaces, and for $n\geq1$ the immediate face inclusions $\partial_{n-1}^\pm P\inertto P$ induce injections of finite sets
  \[
    \Gen_{n-1}(\partial_{n-1}^\pm P)\longrightarrow\Gen_{n-1}(P).
  \]
  For every $0\leq k<n$, $\Gen_k(P)$ has the homotopy type of a finite CW complex of dimension at most $n-k-1$.
  \item\ilb{item:mola-topology-incidence-incidence} \emph{Incidence.}
  Assume $n\geq1$, and use the notation of \lk{definition.3.4.6}{Definition\nobreakspace 3.4.6\null }.
  For every $e\in\Gen_n(P)$, the map
  \[
    \Gen_{n-1}(j_e)\colon\Gen_{n-1}(A_e)\longrightarrow\Gen_{n-1}(P)
  \]
  is injective.
  Every $a\in\Gen_{n-1}(P)$ satisfies
  \[
    \sum_{e\in\Gen_n(P)}\mathbf1_{a\in\operatorname{Out}(e)}+\mathbf1_{a\in\operatorname{In}(P)}=1,
    \qquad
    \sum_{e\in\Gen_n(P)}\mathbf1_{a\in\operatorname{In}(e)}+\mathbf1_{a\in\operatorname{Out}(P)}=1.
  \]
  Thus every $a\in\Gen_{n-1}(P)$ has a unique producer and a unique consumer, and the incidence graph $\operatorname{Inc}(P)$ has no directed cycles.
\end{enumerate}
\end{theorem}
\begin{proof}[prf:mola-topology-incidence]
We prove by induction on $n\geq0$ both~\lk{section*.321}{\textup{{\textup  {(i)}}\null }}--\lk{section*.322}{\textup{{\textup  {(ii)}}\null }} for every $P\in\Mol_n$ and the parallel bound for every $B\in\partial\Mol_n$: $\Gen_n(B)=\varnothing$, $\Gen_{n-1}(B)$ is finite discrete with summand injections $\Gen_{n-1}(\partial_{n-1}^\pm B)\to\Gen_{n-1}(B)$ (for $n\geq1$), and $\Gen_k(B)$ has finite CW homotopy type of dimension at most $n-k-1$ for $0\leq k<n$.
Here $\varnothing$ counts as a finite CW complex of every non-negative dimension bound.

\emph{Step~1: base case $n=0$.}
For $n=0$, every $P\in\Mol_0$ has $P\simeq c_0$ with $\Gen_0(c_0)\simeq\ast$, and every $B\in\partial\Mol_0$ has $B\simeq\varnothing$ with $\Gen_0(\varnothing)=\varnothing$ (\lk{lemma.3.1.18}{Lemma\nobreakspace 3.1.18\null }).
Now assume $n\geq1$ and both claims hold in all dimensions strictly below $n$.

\emph{Step~2: pushout bounds in $\Spa$.}
If $M\to K$ and $M\to L$ are injections of finite discrete sets, then $K\amalg_M L\simeq(K\setminus M)\amalg L$ in $\Spa$ is finite discrete with injective legs.
For all integers $a,b,c\geq0$ and every span $K\leftarrow M\to L$ in $\Spa$ whose terms $K$, $L$, and $M$ have finite CW models of dimensions at most $a$, $b$, and $c$, respectively, the pushout $K\amalg_M L$ has a finite CW model of dimension at most $\max\{a,b\}$ when $M=\varnothing$ and at most $\max\{a,b,c+1\}$ when $M\neq\varnothing$ (\lk{section*.232}{Lemma\nobreakspace 2.9.2\null \nobreakspace\textup{{\textup  {(iii)}}\null }}).

\emph{Step~3: generator bounds for profiles $B\in\partial\Mol_n$.}
Let $\beta\colon\partial c_n\actto B$ be the mark of $B$.
Since $(B,\beta,\id_B)$ is a support of $\beta$, \lk{section*.263}{Lemma\nobreakspace 3.1.12\null \nobreakspace\textup{{\textup  {(iii)}}\null }} shows that $\Gen(B)$ is the pushout of the generating computads of the supports of the two hemispheres of $\beta$ over that of the support of its equator.
By \lk{lemma.2.1.7}{Lemma\nobreakspace 2.1.7\null }, this gives the equivalences
\[
  \Gen_k(B)\simeq\Gen_k(\partial_{n-1}^-B)\mathop{\amalg}_{\Gen_k(B')}\Gen_k(\partial_{n-1}^+B)
  \qquad(0\leq k\leq n)
\]
for $\partial_{n-1}^\pm B\in\Mol_{n-1}$ glued along $B'\in\partial\Mol_{n-1}$.
Since $B\in\Free_{n-1}$ (\lk{lemma.3.1.9}{Lemma\nobreakspace 3.1.9\null }), $\Gen_n(B)=\varnothing$.
For $k=n-1$, the induction hypothesis gives $\Gen_{n-1}(B')=\varnothing$ and finite discreteness of $\Gen_{n-1}(\partial_{n-1}^\pm B)$, so $\Gen_{n-1}(B)\simeq\Gen_{n-1}(\partial_{n-1}^-B)\amalg\Gen_{n-1}(\partial_{n-1}^+B)$ is finite discrete with summand injections from $\partial_{n-1}^\pm B$.
For $0\leq k\leq n-2$, all three terms $\Gen_k(\partial_{n-1}^\pm B)$ and $\Gen_k(B')$ have finite CW dimension at most $(n-1)-k-1=n-k-2$ by induction, so the CW pushout bound of Step~2 yields dimension at most $n-k-1$.

\emph{Step~4: identity molecules and atoms in $\Mol_n$.}
For every $P\in\Mol_n$, $\Gen_n(P)$ is finite discrete by \lk{lemma.3.4.3}{Lemma\nobreakspace 3.4.3\null }; we verify~\lk{section*.321}{\textup{{\textup  {(i)}}\null }}--\lk{section*.322}{\textup{{\textup  {(ii)}}\null }} simultaneously by the inductive generation of $\Mol_n$ (\lk{theorem.3.3.7}{Theorem\nobreakspace 3.3.7\null }).

For an identity molecule $P=\walkingid^*Q$ ($Q\in\Mol_{n-1}$), we have $\Gen_n(P)=\varnothing$ (\lk{proposition.3.2.5}{Proposition\nobreakspace 3.2.5\null }), $\Gen_k(P)=\Gen_k(Q)$ for $0\leq k<n$, and $\partial_{n-1}^\pm P\simeq Q$ with face inclusions $\id_Q$ (\lk{section*.309}{Lemma\nobreakspace 3.4.1\null \nobreakspace\textup{{\textup  {(i)}}\null }}).
Thus $\Gen_{n-1}(P)$ is finite discrete with identity face maps.
For $0\leq k<n-1$, the space $\Gen_k(P)=\Gen_k(Q)$ has a finite CW model of dimension at most $(n-1)-k-1<n-k-1$ by induction.
In~\lk{section*.322}{\textup{{\textup  {(ii)}}\null }}, $\operatorname{In}(P)=\operatorname{Out}(P)=\Gen_{n-1}(P)$, so every $a\in\Gen_{n-1}(P)$ runs from $-$ to $+$ and $\operatorname{Inc}(P)$ is acyclic.

For an atom $P=\At(B)$ ($B\in\partial\Mol_n$), $\Gen_k(\At B)=\Gen_k(B)$ for $0\leq k<n$ (\lk{definition.3.3.1}{Definition\nobreakspace 3.3.1\null }) and $\partial_{n-1}^\pm P\inertto P$ factors through $B\inertto\At B$ (\lk{section*.310}{Lemma\nobreakspace 3.4.1\null \nobreakspace\textup{{\textup  {(ii)}}\null }}), so assertion~\lk{section*.321}{\textup{{\textup  {(i)}}\null }} follows from Step~3.
In~\lk{section*.322}{\textup{{\textup  {(ii)}}\null }}, $\Gen_n(\At B)=\{e\}$ with $j_e=\id_{\At B}$, and $\operatorname{In}(e)=\operatorname{In}(P)=\Gen_{n-1}(\partial_{n-1}^-B)$ and $\operatorname{Out}(e)=\operatorname{Out}(P)=\Gen_{n-1}(\partial_{n-1}^+B)$ partition $\Gen_{n-1}(P)$, so edges run only $-\to e$ and $e\to +$, and $\operatorname{Inc}(\At B)$ is acyclic.

\emph{Step~5: generator bounds for composites $P=P_2\circ_iP_1$.}
Let $P=P_2\circ_iP_1$ be a composite along $R\in\Mol_i$ ($0\leq i<n$) with $P_1,P_2$ satisfying~\lk{section*.321}{\textup{{\textup  {(i)}}\null }}--\lk{section*.322}{\textup{{\textup  {(ii)}}\null }}, and let $\bar u\colon P_1\inertto P$ and $\bar v\colon P_2\inertto P$ be the inert pushout legs (\lk{section*.277}{Theorem\nobreakspace 3.2.3\null \nobreakspace\textup{{\textup  {(iii)}}\null }}), so $\Gen_k(P)\simeq\Gen_k(P_1)\amalg_{\Gen_k(R)}\Gen_k(P_2)$ (\lk{lemma.2.1.7}{Lemma\nobreakspace 2.1.7\null }).

For $k=n-1$, the pushout splits into two cases:
\[
  \Gen_{n-1}(P)\simeq
  \left\{\begin{equations*}[l'l][t]
    \Gen_{n-1}(P_1)\amalg\Gen_{n-1}(P_2) & i<n-1,\\
    \Gen_{n-1}(P_1)\mathop{\amalg}_{\Gen_{n-1}(R)}\Gen_{n-1}(P_2) & i=n-1.
  \end{equations*}\right.
\]
When $i<n-1$, $\Gen_{n-1}(R)=\varnothing$, so $\Gen_{n-1}(P)$ is finite discrete with summand injections $\Gen_{n-1}(\bar u)$ and $\Gen_{n-1}(\bar v)$; by \lk{section*.312}{Lemma\nobreakspace 3.4.1\null \nobreakspace\textup{{\textup  {(iii)}}\null }\nobreakspace\textup{{\textup  {(a)}}\null }}, each face map $\Gen_{n-1}(\partial_{n-1}^\epsilon P)\to\Gen_{n-1}(P)$ is the coproduct of the face injections of $P_1$ and $P_2$, hence injective.
When $i=n-1$, both legs from $\Gen_{n-1}(R)$ are immediate face injections of finite sets by hypothesis, so Step~2 shows that $\Gen_{n-1}(P)$ is their finite set pushout with injective legs $\Gen_{n-1}(\bar u),\Gen_{n-1}(\bar v)$, and \lk{section*.313}{Lemma\nobreakspace 3.4.1\null \nobreakspace\textup{{\textup  {(iii)}}\null }\nobreakspace\textup{{\textup  {(b)}}\null }} makes both immediate face maps of $P$ injective.

For $0\leq k\leq n-2$, put $d=n-k-1\geq1$.
If $i<k$, then $\Gen_k(R)=\varnothing$ and $\Gen_k(P)\simeq\Gen_k(P_1)\amalg\Gen_k(P_2)$ has CW dimension at most $d$.
If $i=k$, then $\Gen_k(R)$ is finite discrete (dimension $0$) by induction for $\Mol_k$, and if $i>k$, $\Gen_k(R)$ has CW dimension at most $i-k-1\leq d-1$ by induction for $\Mol_i$; in both cases the CW pushout bound of Step~2 gives dimension at most $\max\{d,(d-1)+1\}=d$.

\emph{Step~6: incidence graph of a composite $P=P_2\circ_iP_1$.}
Every $e\in\Gen_n(P)\simeq\Gen_n(P_1)\amalg\Gen_n(P_2)$ (\lk{lemma.3.4.2}{Lemma\nobreakspace 3.4.2\null }) comes from a unique factor, say $e\in\Gen_n(P_1)$ with generator support $j_e^{(1)}\colon A_e\inertto P_1$.
Inertness of $\bar u$ gives $j_e=\bar u\circ j_e^{(1)}$ (\lk{section*.102}{Lemma\nobreakspace 1.3.5\null \nobreakspace\textup{{\textup  {(ii)}}\null }}), so injectivity of $\Gen_{n-1}(\bar u),\Gen_{n-1}(\bar v)$ (Step~5) makes $\Gen_{n-1}(j_e)$ injective and transports $\operatorname{In}(e),\operatorname{Out}(e)$ from $P_1$ or $P_2$.

If $i<n-1$, then $\Gen_{n-1}(P)\simeq\Gen_{n-1}(P_1)\amalg\Gen_{n-1}(P_2)$ with $\operatorname{In}(P)=\operatorname{In}(P_1)\amalg\operatorname{In}(P_2)$ and $\operatorname{Out}(P)=\operatorname{Out}(P_1)\amalg\operatorname{Out}(P_2)$.
The producer--consumer equations hold on each summand.
The graphs $\operatorname{Inc}(P_1)$ and $\operatorname{Inc}(P_2)$ cover $\operatorname{Inc}(P)$ and meet only at $-$ and $+$.
Since $-$ has in-degree zero and $+$ has out-degree zero, every directed cycle of $\operatorname{Inc}(P)$ lies in one of the two graphs, so $\operatorname{Inc}(P)$ is acyclic.

If $i=n-1$, identify $\Gen_{n-1}(P_1)$ and $\Gen_{n-1}(P_2)$ with their images in $\Gen_{n-1}(P)$, intersecting in $\Gen_{n-1}(R)=\operatorname{Out}(P_1)=\operatorname{In}(P_2)$, with $\operatorname{In}(P)=\operatorname{In}(P_1)$ and $\operatorname{Out}(P)=\operatorname{Out}(P_2)$.
Off $\Gen_{n-1}(R)$, producers and consumers are unchanged.
For $a\in\Gen_{n-1}(R)$, the induction hypothesis for~\lk{section*.322}{\textup{{\textup  {(ii)}}\null }} gives $+$ as the unique consumer in $P_1$ and $-$ as the unique producer in $P_2$, since $a\in\operatorname{Out}(P_1)\cap\operatorname{In}(P_2)$.
Hence $a$ has its producer in $\Gen_n(P_1)\amalg\{-\}$ and its consumer in $\Gen_n(P_2)\amalg\{+\}$.
Hence every edge between $\Gen_n(P_1)$ and $\Gen_n(P_2)$ runs from $\Gen_n(P_1)$ to $\Gen_n(P_2)$, so every directed cycle lies in $\operatorname{Inc}(P_1)$ or $\operatorname{Inc}(P_2)$, contradicting induction.
This closes both inductions.
\end{proof}

\begin{definition}[Incidence map and floating components]
\label{def:mola-integral-incidence}
Let $n\geq1$ and $P\in\Mol_n$, and use \lk{definition.3.4.6}{Definition\nobreakspace 3.4.6\null }.
The \emph{incidence map} is
\[
  \delta_P\colon\Z^{\Gen_n(P)}\longrightarrow\Z^{\Gen_{n-1}(P)},
  \qquad [e]\longmapsto\sum_{a\in\operatorname{Out}(e)}[a]-\sum_{a\in\operatorname{In}(e)}[a].
\]
A connected component $K$ of the underlying undirected graph of $\operatorname{Inc}(P)|_{\Gen_n(P)}$ is \emph{floating} if no edge of $\operatorname{Inc}(P)$ joins $K$ to $-$ or $+$.
\end{definition}

\begin{proposition}[The incidence matrix is totally unimodular]
\label{prop:mola-incidence-unimodular}
Let $n\geq1$ and $P\in\Mol_n$, with the data of \lk{definition.3.4.6}{Definition\nobreakspace 3.4.6\null } and \lk{definition.3.4.8}{Definition\nobreakspace 3.4.8\null }.
The matrix of $\delta_P$ is totally unimodular, $\operatorname{coker}(\delta_P)$ is free abelian, and for every abelian group $A$ the kernel of $\delta_P\otimes\id_A\colon A^{\Gen_n(P)}\to A^{\Gen_{n-1}(P)}$ consists of the functions constant on each floating component and zero elsewhere; in particular $\ker(\delta_P)$ has $\Z$-basis $\{\sum_{e\in K}[e]:K\text{ floating}\}$.
If for every $e\in\Gen_n(P)$ we have $\operatorname{In}(e)\neq\varnothing$, or if for every $e\in\Gen_n(P)$ we have $\operatorname{Out}(e)\neq\varnothing$, then no component is floating, and for every abelian group $A$, the map $\delta_P\otimes\id_A$ is injective.
\end{proposition}
\begin{proof}[prf:mola-incidence-unimodular]
By \lk{section*.322}{Theorem\nobreakspace 3.4.7\null \nobreakspace\textup{{\textup  {(ii)}}\null }}, $\delta_P$ is a submatrix of the transposed vertex--edge incidence matrix of the directed graph $\operatorname{Inc}(P)$: each row $a\in\Gen_{n-1}(P)$ has $+1$ in the column of its producer (omitted when the producer is $-$), $-1$ in the column of its consumer (omitted when the consumer is $+$), never in the same column by acyclicity, and $0$ elsewhere.
We show by induction on $k\geq1$ that every $k\times k$ submatrix $M$ of $\delta_P$ has $\det M\in\{0,1,-1\}$.
For $k=1$, every entry of $\delta_P$ lies in $\{0,1,-1\}$.
For $k\geq2$, if $M$ has a zero row then $\det M=0$; if $M$ has a row with a single nonzero entry $\pm1$, cofactor expansion along that row gives $\det M\in\{0,1,-1\}$ by induction; otherwise every row of $M$ has one $+1$ and one $-1$, so the sum of all columns of $M$ is $0$ and $\det M=0$.
Hence $\delta_P$ is totally unimodular.
For \(\Gamma=\operatorname{Inc}(P)\) and \(B=\{-,+\}\), the map \(\delta_P\otimes\id_A\) is the relative cellular coboundary \(C^0(\Gamma,B;A)\to C^1(\Gamma,B;A)\), up to sign. Its kernel is \(H^0(\Gamma,B;A)\), with one copy of \(A\) for each component disjoint from \(B\). Since \(H_0(\Gamma,B;\Z)\) is free on those components and \(H_1(\Gamma,B;\Z)\) is a subgroup of a free abelian group, the universal coefficient theorem makes \(H^1(\Gamma,B;\Z)\) free. This is \(\operatorname{coker}\delta_P\).

Assume $\operatorname{In}(e)\neq\varnothing$ for every $e\in\Gen_n(P)$, and let $e_0\in\Gen_n(P)$.
Since $\operatorname{Inc}(P)$ is finite and acyclic (\lk{theorem.3.4.7}{Theorem\nobreakspace 3.4.7\null }), there is a longest directed path $v_r\to\cdots\to v_0=e_0$ in $\operatorname{Inc}(P)$.
If $v_r\in\Gen_n(P)$, then $\operatorname{In}(v_r)\neq\varnothing$ provides an edge into $v_r$, contradicting maximality; hence $v_r=-$, and the component of $e_0$ is not floating.
The case $\operatorname{Out}(e)\neq\varnothing$ for every $e\in\Gen_n(P)$ is dual (forward paths end at $+$).
\end{proof}

\begin{remark}
\label{rem:mola-incidence-boundary-count}
The incidence map also computes the top cellular boundary for the skeletal filtration of $\abs{P}$ (\lk{section*.330}{Proposition\nobreakspace 3.5.5\null \nobreakspace\textup{{\textup  {(i)}}\null }}).
The full boundary of an $n$-cell of $P$ determines the multiplicity of every top generator in it (\lk{section*.331}{Proposition\nobreakspace 3.5.5\null \nobreakspace\textup{{\textup  {(ii)}}\null }}).
\end{remark}

\section{Groupoid completion and automorphisms}\label{sec:mola-invariants}

\begin{proposition}[Groupoid completion of molecules]
\label{prop:mola-groupoid-euler}
Let $n\geq0$.
\begin{enumerate}[label=\textup{(\roman*)}]
  \item\ilb{item:mola-groupoid-euler-marks-induce-equivalences-classifying-spaces} For every $D\in\Free_n$ and every $(E,a)\in\Mol(D)$, the active functor $a$ induces an equivalence $\abs{D}\xrightarrow{\simeq}\abs{E}$ (\lk{notation.1.1.31}{Notation\nobreakspace 1.1.31\null }).
  \item\ilb{item:mola-groupoid-euler-classifying-spaces-molecules-profiles} Every molecule $P\in\Mol_n$ satisfies $\abs{P}\simeq\ast$, and for $n\geq1$ every $n$-profile $B\in\partial\Mol_n$ satisfies $\abs{B}\simeq S^{n-1}$.
\end{enumerate}
\end{proposition}
\begin{proof}[prf:mola-groupoid-euler]
\emph{Assertion~\lk{section*.325}{\textup{{\textup  {(i)}}\null }}.}
The functor $a$ is active, so it induces an equivalence on groupoid completions by \lk{section*.107}{Proposition\nobreakspace 1.3.6\null \nobreakspace\textup{{\textup  {(iv)}}\null }}.

\emph{Assertion~\lk{section*.326}{\textup{{\textup  {(ii)}}\null }}.}
Every $P\in\Mol_n$ has an active mark $c_n\actto P$, so~\lk{section*.325}{\textup{{\textup  {(i)}}\null }} and \lk{section*.55}{Proposition\nobreakspace 1.1.24\null \nobreakspace\textup{{\textup  {(ii)}}\null }} give $\abs{P}\simeq\abs{c_n}\simeq c_0\simeq\ast$.
For $n\geq1$, every $B\in\partial\Mol_n$ has an active map $\partial c_n\actto B$, so~\lk{section*.325}{\textup{{\textup  {(i)}}\null }} and \lk{section*.247}{Proposition\nobreakspace 2.10.1\null \nobreakspace\textup{{\textup  {(i)}}\null }} give $\abs{B}\simeq\abs{\partial c_n}\simeq S^{n-1}$.
\end{proof}

Integral homology turns the incidence map of \lk{definition.3.4.8}{Definition\nobreakspace 3.4.8\null } into a cellular boundary.
The relative homology $H_*(B,A)$ of a map of spaces $A\to B$ is that of its mapping cylinder, with coefficients in $\Z$.
For every free category $C$, we write $C_{\leq-1}=\varnothing$, and we write $\partial c_0=\varnothing$.

\begin{lemma}[Orientation classes of globes]
\label{lem:mola-globe-orientation-classes}
Let $u_0\in H_0(\abs{c_0})$ be the class of the point.
There are unique classes $u_m\in H_m(\abs{c_m},\abs{\partial c_m})$ for $m\geq1$ such that the composite
\[
  H_m\bigl(\abs{c_m},\abs{\partial c_m}\bigr)\xrightarrow{\ \partial\ }H_{m-1}\bigl(\abs{\partial c_m}\bigr)\longrightarrow H_{m-1}\bigl(\abs{\partial c_m},\abs{\partial c_{m-1}}\bigr)
\]
sends $u_m$ to $(\sigma_{m-1}^+)_*u_{m-1}-(\sigma_{m-1}^-)_*u_{m-1}$.
Each $u_m$ generates $H_m(\abs{c_m},\abs{\partial c_m})\cong\Z$.
\end{lemma}
\begin{proof}[prf:mola-globe-orientation-classes]
Let $m\geq1$, and suppose that $u_{m-1}$ is constructed and generates $H_{m-1}(\abs{c_{m-1}},\abs{\partial c_{m-1}})\cong\Z$.
Write $d=(\sigma_{m-1}^+)_*u_{m-1}-(\sigma_{m-1}^-)_*u_{m-1}$.

\emph{The second map.}
Groupoid completion preserves the pushout of \lk{section*.57}{Lemma\nobreakspace 1.1.27\null \nobreakspace\textup{{\textup  {(i)}}\null }}, so $\abs{\partial c_m}$ is the union of two copies of $\abs{c_{m-1}}$ along $\abs{\partial c_{m-1}}$.
By excision, $(\sigma_{m-1}^+)_*u_{m-1}$ and $(\sigma_{m-1}^-)_*u_{m-1}$ form a basis of $H_{m-1}(\abs{\partial c_m},\abs{\partial c_{m-1}})$.
Since $\abs{\partial c_{m-1}}\simeq S^{m-2}$ (\lk{section*.247}{Proposition\nobreakspace 2.10.1\null \nobreakspace\textup{{\textup  {(i)}}\null }}), which is empty for $m=1$, we have $H_{m-1}(\abs{\partial c_{m-1}})=0$.
Hence the second map is injective, and its image is the kernel of the connecting map $\partial'$ to $H_{m-2}(\abs{\partial c_{m-1}})$.
Both hemispheres restrict to the identity of $\partial c_{m-1}$, so $\partial'$ sends both basis elements to $\partial u_{m-1}$.

\emph{The composite.}
Since $\abs{c_m}\simeq\ast$, the map $\partial$ is injective, and its image is the kernel of $H_{m-1}(\abs{\partial c_m})\to H_{m-1}(\ast)$.
For $m=1$, this is the kernel of the sum map $\Z^2\to\Z$, which is $\Z d$.
For $m\geq2$, this is all of $H_{m-1}(\abs{\partial c_m})$, so the image of the composite is $\ker\partial'$.
By injectivity of $\partial$ in dimension $m-1$, the class $\partial u_{m-1}$ is a nonzero element of the free abelian group $H_{m-2}(S^{m-2})$, so $\ker\partial'=\Z d$.
In both cases the composite is injective with image $\Z d$, and $d$ has infinite order.
The preimage $u_m$ of $d$ is therefore unique and generates $H_m(\abs{c_m},\abs{\partial c_m})\cong\Z$.
\end{proof}

\begin{construction}[Relative classes of cells]
\label{con:mola-relative-class}
Let $m\geq0$, let $C\in\Free_m$, and let $x\colon c_m\to C$ be an $m$-cell.
Associate to $x$ a map of pairs $(\abs{c_m},\abs{\partial c_m})\to(\abs{C},\abs{C_{\leq m-1}})$ as follows:
\begin{enumerate}[label=\textup{(\alph*)}]
  \item for $m=0$, with $C_{\leq-1}=\varnothing$ (\lk{notation.2.1.4}{Notation\nobreakspace 2.1.4\null }) and $\partial c_0=\varnothing$ (\lk{notation.1.1.26}{Notation\nobreakspace 1.1.26\null }), take the map of pairs $(\abs{c_0},\varnothing)\to(\abs{C},\varnothing)$ induced by $x$;
  \item for $m\geq1$, take the map of pairs induced on groupoid completions (\lk{notation.1.1.31}{Notation\nobreakspace 1.1.31\null }) by the naturality square of the $(m-1)$-truncation counit along $x$ (\lk{notation.1.1.25}{Notation\nobreakspace 1.1.25\null }) under the equivalence $(c_m)_{\leq m-1}\simeq\partial c_m$ (\lk{lemma.2.1.9}{Lemma\nobreakspace 2.1.9\null }, \lk{corollary.2.3.24}{Corollary\nobreakspace 2.3.24\null }).
\end{enumerate}
The \emph{relative class} of $x$ is the image
\[
  [x]=x_*u_m\in H_m\bigl(\abs{C},\abs{C_{\leq m-1}}\bigr)
\]
of the orientation class of \lk{lemma.3.5.2}{Lemma\nobreakspace 3.5.2\null }.
\end{construction}

\begin{lemma}[Relative classes count generators]
\label{lem:mola-relative-class-count}
Let $m\geq0$, and let $C\in\Free_m$ be a free category such that $\Gen_m(C)$ is finite discrete.
Then the relative classes $[\gamma(e)]$ for $e\in\Gen_m(C)$ form a basis of $H_m(\abs{C},\abs{C_{\leq m-1}})$.
If $m\geq1$, then every $m$-cell $x$ of $C$ satisfies
\[
  [x]=\sum_{e\in\Gen_m(C)}\deg_{\mathbf1_{\{e\}}}(x)\,[\gamma(e)],
\]
where $\deg_{\mathbf1_{\{e\}}}$ is the weighted degree of \lk{definition.2.4.15}{Definition\nobreakspace 2.4.15\null } for the indicator function of $e$.
\end{lemma}
\begin{proof}[prf:mola-relative-class-count]
\emph{Step~1: the basis.}
For $m=0$, $\abs{C}\simeq\Gen_0(C)$ is finite discrete, and the classes of its points form a basis of $H_0(\abs{C})$.
For $m\geq1$, $\abs{C}$ is obtained from $\abs{C_{\leq m-1}}$ by attaching one copy of the pair $(\abs{c_m},\abs{\partial c_m})$ along $\gamma(e)$ for every $e\in\Gen_m(C)$ (\lk{section*.247}{Proposition\nobreakspace 2.10.1\null \nobreakspace\textup{{\textup  {(i)}}\null }}, \lk{corollary.2.4.1}{Corollary\nobreakspace 2.4.1\null }, \lk{definition.2.1.8}{Definition\nobreakspace 2.1.8\null }).
By excision and \lk{lemma.3.5.2}{Lemma\nobreakspace 3.5.2\null }, the classes $[\gamma(e)]=\gamma(e)_*u_m$ form a basis.

\emph{Step~2: additivity.}
Let $m\geq1$.
The relative class $[x]$ depends only on the component of $x$, and $[f\circ x]=f_*[x]$ for every functor $f\colon C\to C'$ in $\Free_m$.
If $x$ factors through $C_{\leq m-1}$, then $[x]$ is the image of a class in $H_m(\abs{C_{\leq m-1}},\abs{C_{\leq m-1}})=0$.
By \lk{section*.72}{Lemma\nobreakspace 1.1.29\null \nobreakspace\textup{{\textup  {(iii)}}\null }}, this applies to every cell that factors through a globe $c_i$ with $i<m$, in particular to every identity.

Let $0\leq i<m$, and let $T=c_m\amalg_{c_i}c_m$.
Since $c_i$ has no $m$-generators, the legs $\mathrm{in}_1$ and $\mathrm{in}_2$ are the generator cells of $T\in\Free_m$ (\lk{lemma.2.1.9}{Lemma\nobreakspace 2.1.9\null }, \lk{lemma.2.1.7}{Lemma\nobreakspace 2.1.7\null }), so $[\mathrm{in}_1]$ and $[\mathrm{in}_2]$ form a basis of $H_m(\abs{T},\abs{T_{\leq m-1}})$ by Step~1.
The retraction $r_{i,m}^+$ of \lk{notation.1.1.10}{Notation\nobreakspace 1.1.10\null } restricts to the identity along $\mathrm{in}_1$ and factors through $c_i$ along $\mathrm{in}_2$, and $r_{i,m}^-$ does so with $\mathrm{in}_1$ and $\mathrm{in}_2$ exchanged.
Hence $(r_{i,m}^+)_*$ and $(r_{i,m}^-)_*$ are the two coordinate projections onto $\Z u_m$.
Since $r_{i,m}^\pm\circ\nabla_{i,m}=\id_{c_m}$ (\lk{section*.66}{Proposition\nobreakspace 1.1.28\null \nobreakspace\textup{{\textup  {(iii)}}\null }\nobreakspace\textup{{\textup  {(d)}}\null }}), we obtain
\[
  [\nabla_{i,m}]=[\mathrm{in}_1]+[\mathrm{in}_2].
\]
A composable pair $(y,z)$ of $m$-cells of $C$ in direction $i$ is a functor $T\to C$, and $z\circ_iy$ is its composite with $\nabla_{i,m}$ (\lk{definition.1.1.22}{Definition\nobreakspace 1.1.22\null }).
Pushing forward along this functor gives $[z\circ_iy]=[y]+[z]$.

\emph{Step~3: the formula.}
The category $C$ is the attachment of $\Gen_m(C)$ to $C_{\leq m-1}\in\Catn{m-1}$ (\lk{definition.2.1.2}{Definition\nobreakspace 2.1.2\null }, \lk{corollary.2.4.1}{Corollary\nobreakspace 2.4.1\null }).
Let $U\subseteq\Map(c_m,C)$ be the union of components on which the formula holds.
By Step~2 and \lk{section*.184}{Lemma\nobreakspace 2.4.16\null \nobreakspace\textup{{\textup  {(i)}}\null }}, $U$ contains the identities and the generators and is closed under composition in every direction.
Hence $U=\Map(c_m,C)$ by \lk{proposition.2.3.26}{Proposition\nobreakspace 2.3.26\null }.
\end{proof}

\begin{proposition}[Incidence is the cellular boundary]
\label{prop:mola-incidence-boundary}
Let $n\geq1$ and $P\in\Mol_n$.
\begin{enumerate}[label=\textup{(\roman*)}]
  \item\ilb{item:mola-incidence-boundary-cellular}
    In the bases of \lk{lemma.3.5.4}{Lemma\nobreakspace 3.5.4\null }, the incidence map $\delta_P$ of \lk{definition.3.4.8}{Definition\nobreakspace 3.4.8\null } is the composite
    \[
      H_n\bigl(\abs{P},\abs{P_{\leq n-1}}\bigr)\xrightarrow{\ \partial\ }H_{n-1}\bigl(\abs{P_{\leq n-1}}\bigr)\longrightarrow H_{n-1}\bigl(\abs{P_{\leq n-1}},\abs{P_{\leq n-2}}\bigr).
    \]
  \item\ilb{item:mola-incidence-boundary-multiplicities}
    If two $n$-cells $x$ and $x'$ of $P$ satisfy $x|_{\partial c_n}\simeq x'|_{\partial c_n}$ in $\Map(\partial c_n,P)$, then $\deg_{\mathbf1_{\{e\}}}(x)=\deg_{\mathbf1_{\{e\}}}(x')$ for every $e\in\Gen_n(P)$.
\end{enumerate}
\end{proposition}
\begin{proof}[prf:mola-incidence-boundary]
The spaces $\Gen_n(P)$ and $\Gen_{n-1}(P)$ are finite discrete (\lk{lemma.3.4.3}{Lemma\nobreakspace 3.4.3\null }, \lk{section*.321}{Theorem\nobreakspace 3.4.7\null \nobreakspace\textup{{\textup  {(i)}}\null }}), so \lk{lemma.3.5.4}{Lemma\nobreakspace 3.5.4\null } applies to $P\in\Free_n$ and to $P_{\leq n-1}\in\Free_{n-1}$.

\emph{Assertion~\lk{section*.330}{\textup{{\textup  {(i)}}\null }}.}
Let $e\in\Gen_n(P)$, with attaching sphere $\beta_e\colon\partial c_n\to P_{\leq n-1}$.
For $n=1$, we have $\partial c_0=\varnothing=P_{\leq-1}$ (\lk{notation.1.1.26}{Notation\nobreakspace 1.1.26\null }, \lk{notation.2.1.4}{Notation\nobreakspace 2.1.4\null }), so $\beta_e$ induces a map of pairs $(\abs{\partial c_1},\varnothing)\to(\abs{P_{\leq0}},\varnothing)$.
For $n\geq2$, we have $(\partial c_n)_{\leq n-2}\simeq\partial c_{n-1}$ (\lk{section*.57}{Lemma\nobreakspace 1.1.27\null \nobreakspace\textup{{\textup  {(i)}}\null }}, \lk{corollary.2.3.24}{Corollary\nobreakspace 2.3.24\null }), so naturality of the $(n-2)$-truncation counit (\lk{notation.1.1.25}{Notation\nobreakspace 1.1.25\null }) yields a map of pairs $(\abs{\partial c_n},\abs{\partial c_{n-1}})\to(\abs{P_{\leq n-1}},\abs{P_{\leq n-2}})$.
By naturality, \lk{construction.3.5.3}{Construction\nobreakspace 3.5.3\null }, and \lk{lemma.3.5.2}{Lemma\nobreakspace 3.5.2\null }, the composite sends $[\gamma(e)]=\gamma(e)_*u_n$ to
\[
  [\beta_e\circ\sigma_{n-1}^+]-[\beta_e\circ\sigma_{n-1}^-].
\]

Let $\epsilon\in\{-,+\}$, and let $Q^\epsilon=\partial_{n-1}^\epsilon B_e\in\Mol_{n-1}$ with mark $q^\epsilon$, in the notation of \lk{notation.3.3.5}{Notation\nobreakspace 3.3.5\null }.
By \lk{proposition.3.3.4}{Proposition\nobreakspace 3.3.4\null } and \lk{section*.310}{Lemma\nobreakspace 3.4.1\null \nobreakspace\textup{{\textup  {(ii)}}\null }}, $\gamma(e)\circ\sigma_{n-1}^\epsilon$ is the composite of $q^\epsilon$ with the inert functor $Q^\epsilon\inertto A_e\xinertto[j_e]P$.
This functor comes from a map of computads (\lk{theorem.2.6.2}{Theorem\nobreakspace 2.6.2\null }), so it factors through an inert functor $f^\epsilon\colon Q^\epsilon\inertto P_{\leq n-1}$ with $\beta_e\circ\sigma_{n-1}^\epsilon\simeq f^\epsilon\circ q^\epsilon$ (\lk{corollary.2.4.1}{Corollary\nobreakspace 2.4.1\null }).
We have
\[
  [q^\epsilon]=\sum_{b\in\Gen_{n-1}(Q^\epsilon)}[\gamma(b)],
\]
by \lk{lemma.3.5.4}{Lemma\nobreakspace 3.5.4\null } and \lk{lemma.3.4.3}{Lemma\nobreakspace 3.4.3\null } for $n\geq2$, and because $Q^\epsilon$ is a point with mark $\id_{c_0}$ for $n=1$ (\lk{lemma.3.1.18}{Lemma\nobreakspace 3.1.18\null }).
By \lk{theorem.3.4.7}{Theorem\nobreakspace 3.4.7\null } for $A_e$ and $P$, the map $\Gen_{n-1}(f^\epsilon)$ is injective, with image $\operatorname{Out}(e)$ for $\epsilon=+$ and $\operatorname{In}(e)$ for $\epsilon=-$ (\lk{definition.3.4.6}{Definition\nobreakspace 3.4.6\null }).
Since generator maps are natural, applying $f^\epsilon_*$ gives
\[
  [\beta_e\circ\sigma_{n-1}^+]=\sum_{a\in\operatorname{Out}(e)}[\gamma(a)],
  \qquad
  [\beta_e\circ\sigma_{n-1}^-]=\sum_{a\in\operatorname{In}(e)}[\gamma(a)].
\]
The difference of these two classes is $\delta_P([e])$.

\emph{Assertion~\lk{section*.331}{\textup{{\textup  {(ii)}}\null }}.}
Since $\abs{P}\simeq\ast$ (\lk{section*.326}{Proposition\nobreakspace 3.5.1\null \nobreakspace\textup{{\textup  {(ii)}}\null }}) and $n\geq1$, we have $H_n(\abs{P})=0$, so $\partial$ is injective.
For every $n$-cell $x$ of $P$, the class $\partial[x]$ is the image of $\partial u_n$ under the lift $\partial c_n\to P_{\leq n-1}$ of $x|_{\partial c_n}$.
By \lk{section*.72}{Lemma\nobreakspace 1.1.29\null \nobreakspace\textup{{\textup  {(iii)}}\null }}, the homotopy class of $x|_{\partial c_n}$ determines that of the lift.
Hence $x|_{\partial c_n}\simeq x'|_{\partial c_n}$ implies $\partial[x]=\partial[x']$, so $[x]=[x']$, and \lk{lemma.3.5.4}{Lemma\nobreakspace 3.5.4\null } gives the equality of degrees.
\end{proof}

\begin{proposition}[Automorphisms of an atom are automorphisms of its faces]
\label{prop:mola-atom-automorphisms}
Let $n\geq0$.
We have $\Aut_{\Mol_0}(c_0)\simeq\ast$, and for $n\geq1$ and every $n$-profile $B\in\partial\Mol_n$,
\[
  \Aut_{\Mol_n}(\At B)\simeq\Aut_{\partial\Mol_n}(B)\simeq\lim_{(i,\epsilon)\in\Face_n^{\op}}\Aut_{\Mol_i}(\partial_i^\epsilon B).
\]
In particular, if $\Aut_{\Mol_i}(\partial_i^\epsilon B)\simeq\ast$ for every $(i,\epsilon)\in\Face_n$, then $\Aut_{\Mol_n}(\At B)\simeq\ast$.
\end{proposition}
\begin{proof}[prf:mola-atom-automorphisms]
Since $\Mol_0\simeq\ast$ (\lk{lemma.3.1.18}{Lemma\nobreakspace 3.1.18\null }), $\Aut_{\Mol_0}(c_0)\simeq\ast$.
For $n\geq1$, full faithfulness of $\At$ (\lk{theorem.3.3.3}{Theorem\nobreakspace 3.3.3\null }) gives $\Aut_{\Mol_n}(\At B)\simeq\Aut_{\partial\Mol_n}(B)$, and \lk{section*.276}{Theorem\nobreakspace 3.2.3\null \nobreakspace\textup{{\textup  {(ii)}}\null }} gives $\partial\Mol_n\simeq\lim_{(i,\epsilon)\in\Face_n^{\op}}\Mol_i$.
Because both the right adjoint $(-)^{\simeq}\colon\CatInf\to\Spa$ and $\Omega$ preserve small limits (\cite[{Corollary~4.4.3.11, \href{https://kerodon.net/tag/01H1}{Tag\nobreakspace 01H1}}]{Lur18}, \cite[{Proposition~4.4.3.17, \href{https://kerodon.net/tag/01D8}{Tag\nobreakspace 01D8}}]{Lur18}, \cite[{Proposition~4.4.3.23, \href{https://kerodon.net/tag/01DA}{Tag\nobreakspace 01DA}}]{Lur18}, \cite[{Corollary~7.1.4.28, \href{https://kerodon.net/tag/02KE}{Tag\nobreakspace 02KE}}]{Lur18}, \cite[{dual of Variant~7.3.8.5, \href{https://kerodon.net/tag/06AZ}{Tag\nobreakspace 06AZ}}]{Lur18}),
\[
  \Aut_{\partial\Mol_n}(B)
  \simeq\Omega_B\bigl((\partial\Mol_n)^{\simeq}\bigr)
  \simeq\lim_{(i,\epsilon)\in\Face_n^{\op}}\Omega_{\partial_i^\epsilon B}(\Mol_i^{\simeq})
  \simeq\lim_{(i,\epsilon)\in\Face_n^{\op}}\Aut_{\Mol_i}(\partial_i^\epsilon B).
\]
\end{proof}

\begin{definition}[Cuts of a molecule]
\label{def:mola-cuts}
Let $n\geq1$, let $0\leq i<n$, and let $(P,p)\in\Mol_n$.
The \emph{space of $i$-cuts} of $(P,p)$ is the fibre
\[
  \Cut_i(P)=\fib_p\Bigl(\nabla_{i,n}^*\colon\Map\bigl(c_n\mathop{\amalg}_{c_i}c_n,P\bigr)\longrightarrow\Map(c_n,P)\Bigr).
\]
When $P=Q'\circ_iQ$ is given as a composite along $R=\partial_i^+Q\simeq\partial_i^-Q'\in\Mol_i$ (\lk{definition.3.2.4}{Definition\nobreakspace 3.2.4\null }), we point $\Cut_i(P)$ at the cut $c_n\amalg_{c_i}c_n\to P$ exhibiting $P=Q'\circ_iQ$.
\end{definition}

\begin{proposition}[Automorphisms of a composite fibre over its cuts]
\label{prop:mola-composite-automorphisms}
Let $n\geq1$, let $0\leq i<n$, and let $P=Q'\circ_iQ\in\Mol_n$ be a composite along $R=\partial_i^+Q\simeq\partial_i^-Q'\in\Mol_i$ (\lk{definition.3.2.4}{Definition\nobreakspace 3.2.4\null }).
Point $\Cut_i(P)$ at the given cut (\lk{definition.3.5.7}{Definition\nobreakspace 3.5.7\null }).
Then there is a fibre sequence of pointed spaces
\[
  \Aut_{\Mol_n}(Q)\mathop{\times}_{\Aut_{\Mol_i}(R)}\Aut_{\Mol_n}(Q')\longrightarrow\Aut_{\Mol_n}(P)\longrightarrow\Cut_i(P),
\]
whose second map is the orbit map of the given cut.
\end{proposition}
\begin{proof}[prf:mola-composite-automorphisms]
By \lk{section*.277}{Theorem\nobreakspace 3.2.3\null \nobreakspace\textup{{\textup  {(iii)}}\null }}, composition is the left fibration $\nabla_{i,n}^*\colon\Mol(c_n\amalg_{c_i}c_n)\to\Mol_n$ with source $\Mol_n\times_{\Mol_i}\Mol_n$.
By \lk{lemma.3.2.2}{Lemma\nobreakspace 3.2.2\null }, its fibre over $(P,p)$ is the space $\Cut_i(P)$ of \lk{definition.3.5.7}{Definition\nobreakspace 3.5.7\null }.
Since $(-)^{\simeq}$ preserves pullbacks and fixes spaces, the fibre over $(P,p)$ of the induced map of cores $(\Mol_n\times_{\Mol_i}\Mol_n)^{\simeq}\to\Mol_n^{\simeq}$ is again $\Cut_i(P)$, pointed at the given cut when $(\Mol_n\times_{\Mol_i}\Mol_n)^{\simeq}$ is pointed at $(Q,Q')$.
Since $\Omega$ also preserves pullbacks, taking loop spaces yields the displayed fibre sequence with connecting map the orbit map of the given cut.
\end{proof}

\section{The walking scalar and a whiskering}\label{sec:mola-examples}

\begin{lemma}[The groupoid completion of $\partial c_n$ is an $n$-profile]
\label{lem:mola-sphere-profile}
Let $n\geq2$.
The support of $\partial c_n\to c_0$ in $\Catn{n-1}$ is $\partial c_n\xactto[\eta_{\partial c_n}]\abs{\partial c_n}\inertto c_0$ (\lk{notation.1.1.31}{Notation\nobreakspace 1.1.31\null }).
In particular, $(\abs{\partial c_n},\eta_{\partial c_n})\in\partial\Mol_n$, and $\abs{\partial c_n}\simeq S^{n-1}$.
\end{lemma}
\begin{proof}[prf:mola-sphere-profile]
By \lk{proposition.1.3.6}{Proposition\nobreakspace 1.3.6\null }\lk{section*.105}{\textup{{\textup  {(ii)}}\null }}--\lk{section*.106}{\textup{{\textup  {(iii)}}\null }} and \lk{lemma.1.1.29}{Lemma\nobreakspace 1.1.29\null }, the support of $\partial c_n\to c_0$ in $\Catn{n-1}$ is $\partial c_n\xactto[\eta_{\partial c_n}]\abs{\partial c_n}\inertto c_0$.
Since $\abs{\partial c_n}\in\Spa=\Free_0\hookrightarrow\Free_{n-1}$ (\lk{definition.2.1.2}{Definition\nobreakspace 2.1.2\null }, \lk{corollary.2.6.9}{Corollary\nobreakspace 2.6.9\null }), we have $(\abs{\partial c_n},\eta_{\partial c_n})\in\partial\Mol_n$ (\lk{definition.3.1.1}{Definition\nobreakspace 3.1.1\null }).
Moreover, $\abs{\partial c_n}\simeq S^{n-1}$ by \lk{section*.247}{Proposition\nobreakspace 2.10.1\null \nobreakspace\textup{{\textup  {(i)}}\null }}.
\end{proof}

\begin{definition}[The walking scalar $n$-cell]
\label{def:mola-walking-scalar}
For every $n\geq2$, the \emph{walking scalar $n$-cell} is the $n$-atom (\lk{definition.3.3.1}{Definition\nobreakspace 3.3.1\null }, \lk{lemma.3.6.1}{Lemma\nobreakspace 3.6.1\null })
\[
  \mathsf b_n=\At\bigl(\abs{\partial c_n},\eta_{\partial c_n}\bigr)\in\Mol_n.
\]
\end{definition}

\begin{example}[The walking scalar]
\label{ex:mola-walking-scalar}
Let $n\geq2$, and let $\mathsf b_n=\At(\abs{\partial c_n},\eta_{\partial c_n})\in\Mol_n$ be the walking scalar $n$-cell (\lk{definition.3.6.2}{Definition\nobreakspace 3.6.2\null }).
Since $\abs{\partial c_n}\in\Spa=\Cpd_0\hookrightarrow\Cpd_{n-1}$, \lk{definition.3.3.1}{Definition\nobreakspace 3.3.1\null }, \lk{definition.2.1.2}{Definition\nobreakspace 2.1.2\null }, and \lk{lemma.3.6.1}{Lemma\nobreakspace 3.6.1\null } give
\[
  \Gen_0(\mathsf b_n)\simeq S^{n-1},
  \qquad
  \Gen_k(\mathsf b_n)=\varnothing\quad(0<k<n),
  \qquad
  \Gen_n(\mathsf b_n)\simeq\ast,
\]
attaining the bound $\dim\Gen_0(P)\leq n-1$ in \lk{section*.321}{Theorem\nobreakspace 3.4.7\null \nobreakspace\textup{{\textup  {(i)}}\null }}.
For $n=2$ this gives a non-discrete generator space in the least possible dimension.

By full faithfulness of $\At$ (\lk{theorem.3.3.3}{Theorem\nobreakspace 3.3.3\null }), \cite[{Corollary~4.6.8.18, \href{https://kerodon.net/tag/02R3}{Tag\nobreakspace 02R3}}]{Lur18}, and the adjunction equivalence $\eta_{\partial c_n}^*$ for $\abs{-}\dashv\iota$ (\lk{section*.54}{Proposition\nobreakspace 1.1.24\null \nobreakspace\textup{{\textup  {(i)}}\null }}, \lk{lemma.1.1.29}{Lemma\nobreakspace 1.1.29\null }),
\[
  \operatorname{End}_{\Mol_n}(\mathsf b_n)
  \simeq\fib_{\eta_{\partial c_n}}\Bigl(\eta_{\partial c_n}^*\colon\Map(\abs{\partial c_n},\abs{\partial c_n})\xrightarrow{\ \simeq\ }\Map(\partial c_n,\abs{\partial c_n})\Bigr)
  \simeq\ast,
\]
so $\Aut_{\Mol_n}(\mathsf b_n)\simeq\ast$ (\lk{proposition.3.5.6}{Proposition\nobreakspace 3.5.6\null }).

The unique $n$-generator $e\in\Gen_n(\mathsf b_n)$ has $\operatorname{In}(e)=\operatorname{Out}(e)=\varnothing$, so $\{e\}$ is floating with $\delta_{\mathsf b_n}=0$ (\lk{definition.3.4.6}{Definition\nobreakspace 3.4.6\null }, \lk{definition.3.4.8}{Definition\nobreakspace 3.4.8\null }).
Thus the hypothesis that $\operatorname{In}(e)\neq\varnothing$ for all $e\in\Gen_n(P)$, or $\operatorname{Out}(e)\neq\varnothing$ for all $e\in\Gen_n(P)$, cannot be omitted from the injectivity assertion of \lk{proposition.3.4.9}{Proposition\nobreakspace 3.4.9\null }.
The faces $a\sigma_{n-1}^\pm$ of the mark $a\colon c_n\actto\mathsf b_n$ lie in the same component of $\Map(c_{n-1},\mathsf b_n)$, since $S^{n-1}$ is connected.
The cells $a$ and $1_{a\sigma_{n-1}^-}$ have degrees $\deg_n(a)=1$ and $\deg_n(1_{a\sigma_{n-1}^-})=0$ (\lk{section*.184}{Lemma\nobreakspace 2.4.16\null \nobreakspace\textup{{\textup  {(i)}}\null }}), and distinct full boundaries, in accordance with \lk{section*.331}{Proposition\nobreakspace 3.5.5\null \nobreakspace\textup{{\textup  {(ii)}}\null }}.
Indeed, the inclusion of the base of the atom identifies $(\mathsf b_n)_{\leq n-1}$ with $\abs{\partial c_n}\simeq S^{n-1}$ (\lk{definition.3.3.1}{Definition\nobreakspace 3.3.1\null }, \lk{corollary.2.4.1}{Corollary\nobreakspace 2.4.1\null }, \lk{lemma.3.6.1}{Lemma\nobreakspace 3.6.1\null }), and both boundaries lift to this base, uniquely up to contractible choice (\lk{section*.72}{Lemma\nobreakspace 1.1.29\null \nobreakspace\textup{{\textup  {(iii)}}\null }}).
Under $\Map(\partial c_n,S^{n-1})\simeq\Map(S^{n-1},S^{n-1})$, the attaching boundary of $a$ is the identity, whereas the boundary of the identity cell factors through $\abs{c_{n-1}}\simeq\ast$.
\end{example}

\begin{example}[One top generator does not make an atom]
\label{ex:mola-whiskering-not-atom}
Let $P=\walkingid^*(c_1)\circ_0c_2\in\Mol_2$ be the $0$-composite along $c_0\simeq\partial_0^+c_2\simeq\partial_0^-(\walkingid^*c_1)$ (\lk{lemma.3.1.18}{Lemma\nobreakspace 3.1.18\null }, \lk{definition.3.2.4}{Definition\nobreakspace 3.2.4\null }), representing whiskering a $2$-cell by a $1$-cell.
Here $\Gen(P)\simeq\Gen(c_2)\amalg_{\Gen(c_0)}\Gen(\walkingid^*c_1)$ (\lk{section*.277}{Theorem\nobreakspace 3.2.3\null \nobreakspace\textup{{\textup  {(iii)}}\null }}), with $\Gen_2(c_2)\simeq\ast$, $\#\Gen_1(c_2)=2$, $\Gen_2(\walkingid^*c_1)=\varnothing$, $\#\Gen_1(\walkingid^*c_1)=1$, and $\Gen_1(c_0)=\Gen_2(c_0)=\varnothing$ (\lk{definition.3.3.1}{Definition\nobreakspace 3.3.1\null }, \lk{proposition.3.2.5}{Proposition\nobreakspace 3.2.5\null }, \lk{section*.276}{Theorem\nobreakspace 3.2.3\null \nobreakspace\textup{{\textup  {(ii)}}\null }}).
By colimit preservation of $\Gen_k$ (\lk{lemma.2.1.7}{Lemma\nobreakspace 2.1.7\null }), $\Gen_2(P)\simeq\ast$ and $\#\Gen_1(P)=2+1=3$.
By \lk{lemma.3.4.1}{Lemma\nobreakspace 3.4.1\null }\lk{section*.309}{\textup{{\textup  {(i)}}\null }}, \lk{section*.312}{\textup{{\textup  {(iii)}}\null }\nobreakspace \textup{{\textup  {(a)}}\null }} and \lk{corollary.3.3.21}{Corollary\nobreakspace 3.3.21\null }, both immediate faces are $\partial_1^\epsilon(P)\simeq c_1\circ_0c_1\simeq[2]\in\Mol_1$ ($\epsilon\in\{-,+\}$), each with $\#\Gen_1([2])=2$.
Hence $\Gen_1(\At(\partial P))\simeq\Gen_1(\partial_1^-P)\amalg\Gen_1(\partial_1^+P)$ (\lk{section*.276}{Theorem\nobreakspace 3.2.3\null \nobreakspace\textup{{\textup  {(ii)}}\null }}, \lk{lemma.2.1.7}{Lemma\nobreakspace 2.1.7\null }) has cardinality $2+2=4\neq3=\#\Gen_1(P)$.
Thus $\At(\partial P)\to P$ is not an equivalence, so $P$ is not an atom (\lk{corollary.3.3.6}{Corollary\nobreakspace 3.3.6\null }) despite having a single $2$-generator.
\end{example}

\endgroup 
\begingroup 
\nn{}

\chapter{Operations on molecules}\label{chap:opmol-operations}

This chapter develops the three operations on molecules used in later chapters: suspension, cell-reversal dualities, and the lax Gray tensor product.
Suspension restricts to a fully faithful functor $\Sigma\colon\Mol_n\hookrightarrow\Mol_{n+1}$ (\lk{proposition.4.1.11}{Proposition\nobreakspace 4.1.11\null }, \lk{proposition.4.1.12}{Proposition\nobreakspace 4.1.12\null }) with $\Gen_0(\Sigma P)\simeq\{-,+\}$ and $\Gen_{k+1}(\Sigma P)\simeq\Gen_k(P)$ for $0\leq k\leq n$ (\lk{proposition.4.1.10}{Proposition\nobreakspace 4.1.10\null }).
Its essential image consists of the molecules $(P,p)$ whose mark endpoints induce $\{-,+\}\simeq\Gen_0(P)$ and whose positive-dimensional generators all run from $-$ to $+$ (\lk{proposition.4.1.14}{Proposition\nobreakspace 4.1.14\null }).
For $n\geq1$, the condition on $\Gen_0(P)$ alone does not suffice (\lk{counterexample.4.1.16}{Counterexample\nobreakspace 4.1.16\null }).
Reversing cells in every subset $U\subseteq\{1,\ldots,n\}$ of directions acts on $\Mol_n$, exchanges the corresponding signed faces, and exhausts $\Aut(\Catn{n})$ (\lk{proposition.4.2.2}{Proposition\nobreakspace 4.2.2\null }, \lk{definition.4.2.1}{Definition\nobreakspace 4.2.1\null }).
The cartesian product $c_a\times c_b$ of two positive-dimensional globes is never free (\lk{proposition.4.3.1}{Proposition\nobreakspace 4.3.1\null }).
Campion's Gray tensor product preserves free categories, molecules, and atoms (\lk{theorem.4.3.33}{Theorem\nobreakspace 4.3.33\null }, \lk{lemma.4.3.34}{Lemma\nobreakspace 4.3.34\null }).
It gives a monoidal structure on $\Mol_\omega$ with additive effective dimension (\lk{lemma.4.3.34}{Lemma\nobreakspace 4.3.34\null }).

\begin{notation}[Standing notation for this chapter]
\label{not:opmol-chapter-notation}
Throughout this chapter, we use the following notation:
\begin{enumerate}[label=\textup{(\arabic*)}]
  \item $S_n$ denotes the set of generating active maps (\lk{definition.1.2.11}{Definition\nobreakspace 1.2.11\null }), $\mathbf{S}C$ denotes the Segal model of suspension (\lk{construction.4.1.1}{Construction\nobreakspace 4.1.1\null }), and $U,V\subseteq\{1,\ldots,n\}$ denote subsets of reversed directions (\lk{definition.4.2.1}{Definition\nobreakspace 4.2.1\null }).
  \item $\partial$ denotes globular, Leibniz, and molecule boundaries, $\mathrm{bd}_k\colon\partial c_k\to c_k$ denotes the globe boundary inclusion (\lk{notation.1.1.26}{Notation\nobreakspace 1.1.26\null }), and $d$ denotes the chain differential of an augmented directed complex (\lk{notation.4.3.23}{Notation\nobreakspace 4.3.23\null }).
  \item $\nu$ denotes the Steiner nerve (\lk{notation.4.3.23}{Notation\nobreakspace 4.3.23\null }), $\gamma$ denotes the cell of a generator (\lk{definition.2.1.8}{Definition\nobreakspace 2.1.8\null }), and $\alpha_{a,b}$ denotes the recursive attaching sphere of $c_a\otimes c_b$ (\lk{proposition.4.4.3}{Proposition\nobreakspace 4.4.3\null }).
\end{enumerate}
\end{notation}

This chapter relies on \lk{section.A.3}{Section\nobreakspace A.3\null }, \lk{section.A.7}{Section\nobreakspace A.7\null }, and \lk{section.A.8}{Section\nobreakspace A.8\null } of the literature appendix.

\section{Suspension}\label{sec:opmol-suspension}

\subsection{Segal computation of suspension}

\begin{construction}[The pointwise suspension presheaf]
\label{con:opmol-suspension-model}
For $C\in\Catn{n}$, write $\mathbf{S}C=\Sigma^\Delta(N_nC)$ for the simplicial suspension of its reduced complete Segal nerve (\lk{definition.1.1.18}{Definition\nobreakspace 1.1.18\null }, \lk{theorem.A.3.6}{Theorem\nobreakspace A.3.6\null }).
Write $p_1$ and $p'$ for the projections of $(\Delta^{\op})^{n+1}$ to its first coordinate and its remaining coordinates.
\end{construction}

\needspace{8\baselineskip}
\begin{lemma}[Suspension and hom categories in the reduced Segal model]
\label{lem:opmol-suspension-segal}
Let $n\geq0$, with $\mathbf{S}C$ as in \lk{construction.4.1.1}{Construction\nobreakspace 4.1.1\null }.
\begin{enumerate}[label=\textup{(\roman*)}]
  \item\ilb{item:opmol-suspension-segal-reduced-complete-model}
  For every $C\in\Catn{n}$, the $(n+1)$-fold simplicial space $\mathbf{S}C$ is a reduced complete $(n+1)$-fold Segal space with levelwise decomposition
  \begin{equation}\label{eq:opmol-suspension-levels}
    (\mathbf{S}C)_{m_1,\mathbf m'}\simeq\{-,+\}\amalg\coprod_{\varphi\colon[m_1]\twoheadrightarrow[1]}(N_nC)_{\mathbf m'}
    \qquad\bigl((m_1,\mathbf m')\in(\Delta^{\op})^{n+1}\bigr),
  \end{equation}
  where the coproduct runs over all surjections $\varphi\colon[m_1]\twoheadrightarrow[1]$ in $\Delta$ (empty for $m_1=0$).
  Under $N_{n+1}(\partial c_1)\simeq p_1^*\partial\Delta^1$ (\lk{section*.58}{Lemma\nobreakspace 1.1.27\null \nobreakspace\textup{{\textup  {(ii)}}\null }}), equipping $\mathbf{S}C$ with $p_1^*\partial\Delta^1\to\mathbf{S}C$ makes $\mathbf{S}C$ the nerve of a bipointed $(n+1)$-category.
  \item\ilb{item:opmol-suspension-segal-internal-hom-reduced-complete-object}
  For every $(Y,x_-,x_+)\in(\Catn{n+1})_{\partial c_1/}$, the fibre
  \[
    \Hom_Y(x_-,x_+)=(N_{n+1}Y)_{1,-}\mathop{\times}_{(N_{n+1}Y)_{0,-}\times(N_{n+1}Y)_{0,-}}\{(x_-,x_+)\}
  \]
  along $(d_1,d_0)$ in coordinate~$1$ is a reduced complete $n$-fold Segal space, and defines a functor $\Hom_{(-)}(-,+)\colon(\Catn{n+1})_{\partial c_1/}\to\Catn{n}$ right adjoint to $C\mapsto\mathbf{S}C$.
\end{enumerate}
\end{lemma}
\begin{proof}[prf:opmol-suspension-segal]
Put $\cE=\Fun((\Delta^{\op})^n,\Spa)$ and identify $\Fun((\Delta^{\op})^{n+1},\Spa)\simeq\Fun(\Delta^{\op},\cE)$.
By \lk{theorem.A.3.6}{Theorem\nobreakspace A.3.6\null }, an object $X\in\Fun(\Delta^{\op},\cE)$ lies in $\Catn{n+1}$ if and only if $X_{m_1}\in\Catn{n}\hookrightarrow\cE$ for every $[m_1]\in\Delta^{\op}$, $X_0\in\Spa\hookrightarrow\Catn{n}$, $X_\bullet$ is Segal in $\cE$, and $X_{\bullet,\mathbf0}\in\Fun(\Delta^{\op},\Spa)$ is a complete Segal space.

\emph{Assertion~\lk{section*.336}{\textup{{\textup  {(i)}}\null }}.}
First, let $\Lambda$ be a small set and let $\{Y_\lambda\}_{\lambda\in\Lambda}$ be a family of objects in $\Catn{n}$; we show that the pointwise coproduct $Y=\coprod_{\lambda\in\Lambda}Y_\lambda$ in $\cE$ lies in $\Catn{n}$.
Reducedness is pointwise.
Let $W=\coprod_{\lambda\in\Lambda}W_\lambda\to\const_\Lambda$ be a one-variable simplicial row of $Y$, and let $K\in\{\Delta^m,I[m],\mathrm{N}J\}$, where $I[m]=\Delta^1\amalg_{\Delta^0}\cdots\amalg_{\Delta^0}\Delta^1$ is the $m$-spine ($I[0]=\Delta^0$) and $\mathrm{N}J$ is the discrete nerve of the walking isomorphism (\lk{notation.2.2.1}{Notation\nobreakspace 2.2.1\null }).
Since $\const_\Lambda=N_1(\Lambda)$ is complete (\lk{section*.54}{Proposition\nobreakspace 1.1.24\null \nobreakspace\textup{{\textup  {(i)}}\null }}), we have $\Map(K,\const_\Lambda)\simeq\Lambda$.
By universality of colimits in $\Spa$ \cite[{Corollary~7.7.3.23, \href{https://kerodon.net/tag/05V5}{Tag\nobreakspace 05V5}}]{Lur18}, we obtain $\Map(K,W)\simeq\coprod_{\lambda\in\Lambda}\Map(K,W_\lambda)$.
Hence Segalness and completeness pass from the summands $W_\lambda$ to $W$, so $Y\in\Catn{n}$.

Since $\Delta^1_{m_1}=\{\const_-,\const_+\}\amalg\operatorname{Surj}([m_1],[1])$, the defining pushout of $\mathbf{S}C$ collapses the constant summands $\{\const_-,\const_+\}\times N_nC$ to $\{-,+\}$, yielding \lk{equation.4.1}{Equation\nobreakspace 4.1\null }.
A map $u\colon[a]\to[b]$ in $\Delta$ fixes $\{-,+\}$; it sends the $\varphi$-summand identically to the $(\varphi\circ u)$-summand when $\varphi\circ u$ is surjective, and to $\{\epsilon\}$ when $\varphi\circ u=\const_\epsilon$.
By the coproduct observation, every level $(\mathbf{S}C)_{m_1}\simeq\const_{\{-,+\}}\amalg\coprod_{\operatorname{Surj}([m_1],[1])}N_nC$ lies in $\Catn{n}$, and $(\mathbf{S}C)_0=\const_{\{-,+\}}\in\Spa$.

In direction~$1$, $(\mathbf{S}C)_1\simeq\{-\}\amalg\{+\}\amalg N_nC$ maps via $(d_1,d_0)$ to $(-,-)$, $(+,+)$, and $(-,+)$, respectively.
For $m_1\geq2$, universality of colimits in $\Spa$ splits the $m_1$-fold fibre product over $\{-,+\}$ by vertex tuples.
Each constant tuple contributes a terminal presheaf, a single jump from $-$ to $+$ contributes $N_nC$, and every tuple with a reverse edge contributes the empty presheaf.
The Segal map identifies these summands with \lk{equation.4.1}{Equation\nobreakspace 4.1\null }.
For completeness in direction~$1$, put $W=(\mathbf{S}C)_{\bullet,\mathbf0}$ and let $q\colon W\to\Delta^1=N_1c_1$ be induced by the unique map $C\to\{\bullet\}$.
Since $\Delta^1$ is complete (\lk{theorem.A.3.6}{Theorem\nobreakspace A.3.6\null }), $\Map(\mathrm{N}J,\Delta^1)\simeq\{-,+\}$ consists of the two constant maps $\const_\epsilon$.
By \lk{equation.4.1}{Equation\nobreakspace 4.1\null }, the fibre of $q$ over each vertex $\epsilon$ is $\ast$, so the fibre of $\Map(\mathrm{N}J,q)$ over $\const_\epsilon$ is $\Map(\mathrm{N}J,\ast)\simeq\ast$.
Hence $W_0=\{-,+\}\xrightarrow{\simeq}\Map(\mathrm{N}J,W)$, and $W$ is complete (\lk{proposition.A.3.12}{Proposition\nobreakspace A.3.12\null }).
Since $N_{n+1}(\partial c_1)\simeq p_1^*\partial\Delta^1$ (\lk{section*.58}{Lemma\nobreakspace 1.1.27\null \nobreakspace\textup{{\textup  {(ii)}}\null }}), $\mathbf{S}C$ is the nerve of a bipointed $(n+1)$-category.

\emph{Assertion~\lk{section*.337}{\textup{{\textup  {(ii)}}\null }}.}
Let $(Y,x_-,x_+)\in(\Catn{n+1})_{\partial c_1/}$ and put $Y_0=(N_{n+1}Y)_{0,\mathbf0}$.
Both $(N_{n+1}Y)_1$ and $\const_{Y_0}$ lie in the reflective subcategory $\Catn{n}\hookrightarrow\cE$ (\lk{theorem.A.3.6}{Theorem\nobreakspace A.3.6\null }), which is closed under limits \cite[{Corollary~7.1.4.28, \href{https://kerodon.net/tag/02KE}{Tag\nobreakspace 02KE}}]{Lur18}.
Hence $\Hom_Y(x_-,x_+)=(N_{n+1}Y)_1\times_{\const_{Y_0\times Y_0}}\const_{\{(x_-,x_+)\}}$ lies in $\Catn{n}$.

For each $[m]\in\Delta$, the functor $F_m=p_1^*\Delta^m\times p'^*(-)\colon\cE\to\Fun(\Delta^{\op},\cE)$ preserves small colimits (\cite[{Corollary~7.7.3.23, \href{https://kerodon.net/tag/05V5}{Tag\nobreakspace 05V5}}]{Lur18}, \cite[{Proposition~7.1.8.2 and its dual, \href{https://kerodon.net/tag/05QG}{Tag\nobreakspace 05QG}}]{Lur18}) and carries each representable $\yo(\mathbf m')$ to $\yo([m],\mathbf m')$, with $\yo(\ast)=\ast$ for $n=0$.
By \cite[{Proposition~8.4.5.1, \href{https://kerodon.net/tag/03WN}{Tag\nobreakspace 03WN}}]{Lur18} and Yoneda (\cite[{Theorem~8.3.3.13, \href{https://kerodon.net/tag/03NJ}{Tag\nobreakspace 03NJ}}]{Lur18}, \cite[{Proposition~8.4.2.5, \href{https://kerodon.net/tag/03W6}{Tag\nobreakspace 03W6}}]{Lur18}), its right adjoint sends $Z\in\Fun(\Delta^{\op},\cE)$ to $Z_m$, naturally in $[m]\in\Delta^{\op}$ and $Z$, giving $\Map(p_1^*\Delta^m\times p'^*X,Z)\simeq\Map_{\cE}(X,Z_m)$.
Evaluating at $m=1,0$ on the pushout defining $\mathbf{S}C$ under $p_1^*\partial\Delta^1\xrightarrow{(x_-,x_+)}N_{n+1}Y$ \cite[{Corollary~4.6.8.18, \href{https://kerodon.net/tag/02R3}{Tag\nobreakspace 02R3}}]{Lur18} yields
\begin{equations*}[rL]
  \Map_{\partial c_1/}\bigl(\mathbf{S}C,(Y,x_-,x_+)\bigr)
  &\simeq\Map_{\cE}\bigl(N_nC,(N_{n+1}Y)_1\bigr)\mathop{\times}_{\Map_{\cE}(N_nC,\const_{Y_0\times Y_0})}\Map_{\cE}\bigl(N_nC,\{(x_-,x_+)\}\bigr)\\
  &\simeq\Map_{\Catn{n}}\bigl(C,\Hom_Y(x_-,x_+)\bigr),
\end{equations*}
establishing the adjunction \cite[{dual of Corollary~6.2.6.2, \href{https://kerodon.net/tag/02J9}{Tag\nobreakspace 02J9}}]{Lur18}.
\end{proof}

\begin{definition}[Suspension]
\label{def:opmol-suspension}
The \emph{suspension} on $\Catn{n}$ is the left adjoint
\[
  \Sigma\colon\Catn{n}\longrightarrow(\Catn{n+1})_{\partial c_1/}
\]
of the functor sending $(Y,x_-,x_+)$ to $\Hom_Y(x_-,x_+)$ (\lk{section*.337}{Lemma\nobreakspace 4.1.2\null \nobreakspace\textup{{\textup  {(ii)}}\null }}).
\end{definition}

The computation in \lk{lemma.4.1.2}{Lemma\nobreakspace 4.1.2\null } gives the natural equivalence $N_{n+1}(\Sigma C)\simeq\Sigma^\Delta(N_nC)$, respecting the two endpoints.

\begin{proposition}[Hom categories of a suspension]
\label{prop:opmol-suspension-homs}
Let $n\geq0$.
For every $C\in\Catn{n}$, there are natural equivalences
\[
  \Hom_{\Sigma C}(-,+)\simeq C,
  \qquad
  \Hom_{\Sigma C}(-,-)\simeq\{\bullet\}\simeq\Hom_{\Sigma C}(+,+),
  \qquad
  \Hom_{\Sigma C}(+,-)=\varnothing.
\]
In particular, the unit $C\to\Hom_{\Sigma C}(-,+)$ is an equivalence, and $\Sigma\colon\Catn{n}\to(\Catn{n+1})_{\partial c_1/}$ is fully faithful.
\end{proposition}
\begin{proof}[prf:opmol-suspension-homs]
By \lk{equation.4.1}{Equation\nobreakspace 4.1\null } (\lk{section*.336}{Lemma\nobreakspace 4.1.2\null \nobreakspace\textup{{\textup  {(i)}}\null }}), the fibres of $(\mathbf{S}C)_1\to\{-,+\}^2$ over $(-,+)$, $(-,-)$, $(+,+)$, and $(+,-)$ are $N_nC$, $\ast$, $\ast$, and $\varnothing$, respectively.
By \lk{section*.337}{Lemma\nobreakspace 4.1.2\null \nobreakspace\textup{{\textup  {(ii)}}\null }}, these are the four asserted hom categories.
Hence the unit $C\xrightarrow{\simeq}\Hom_{\Sigma C}(-,+)$ is an equivalence, so $\Sigma$ is fully faithful.
\end{proof}

\begin{lemma}[Suspension shifts globes, faces, units and composites]
\label{lem:opmol-suspension-globes}
Let $n\geq0$.
The functor $\Sigma\colon\Catn{n}\to(\Catn{n+1})_{\partial c_1/}$ (\lk{definition.4.1.3}{Definition\nobreakspace 4.1.3\null }) is compatible with $\Catn{k}\hookrightarrow\Catn{n}$ for every $0\leq k\leq n$ (\lk{lemma.1.1.29}{Lemma\nobreakspace 1.1.29\null }).
On gaunt strict $n$-categories (\lk{theorem.A.3.10}{Theorem\nobreakspace A.3.10\null }) it agrees naturally with the strict suspension (\lk{notation.1.1.10}{Notation\nobreakspace 1.1.10\null }).
On globes and their boundaries, it satisfies
\begin{equations*}[rL1rL]
  \Sigma\varnothing&\simeq\partial c_1,\\
  \Sigma c_k&\simeq c_{k+1} &&(0\leq k\leq n),\\
  \Sigma\partial c_k&\simeq\partial c_{k+1} &&(0\leq k\leq n+1).
\end{equations*}
The face, identity and boundary maps satisfy
\begin{equations*}[rL1rL]
  \Sigma\sigma_i^\epsilon&\simeq\sigma_{i+1}^\epsilon &&(0\leq i<k\leq n),\\
  \Sigma\walkingid&\simeq\walkingid\colon c_{k+1}\to c_k &&(1\leq k\leq n),\\
  \Sigma(\partial c_k\to c_k)&\simeq(\partial c_{k+1}\to c_{k+1}) &&(0\leq k\leq n).
\end{equations*}
For $0\leq i<k\leq n$, the binary composites satisfy
\[
  \Sigma(c_k\amalg_{c_i}c_k)\simeq c_{k+1}\amalg_{c_{i+1}}c_{k+1},
  \qquad
  \Sigma\nabla_{i,k}\simeq\nabla_{i+1,k+1}.
\]
\end{lemma}
\begin{proof}[prf:opmol-suspension-globes]
Formula~\lk{equation.4.1}{Equation\nobreakspace 4.1\null } (\lk{section*.336}{Lemma\nobreakspace 4.1.2\null \nobreakspace\textup{{\textup  {(i)}}\null }}) preserves constancy in the last $n-k$ coordinates (\lk{section*.54}{Proposition\nobreakspace 1.1.24\null \nobreakspace\textup{{\textup  {(i)}}\null }}).
Hence $\Sigma$ is compatible with $\Catn{k}\hookrightarrow\Catn{n}$.
In this proof, write $\Sigma^{\mathrm{str}}$ for the strict suspension, with objects $-,+$.

\emph{Step~1: $\Sigma A\simeq\Sigma^{\mathrm{str}}A$ for $A\in\Theta_n$.}
We have $\Sigma^{\mathrm{str}}A=([1];A)\in\Theta_{n+1}$ (\lk{notation.1.1.12}{Notation\nobreakspace 1.1.12\null }, \cite[{Definition~6.1}]{BSP21}), so both $A$ and $\Sigma^{\mathrm{str}}A$ are compact gaunt (\lk{lemma.1.1.20}{Lemma\nobreakspace 1.1.20\null }).
Hence \lk{theorem.A.3.6}{Theorem\nobreakspace A.3.6\null }, \lk{section*.47}{Lemma\nobreakspace 1.1.19\null \nobreakspace\textup{{\textup  {(ii)}}\null }}, and \lk{lemma.4.1.2}{Lemma\nobreakspace 4.1.2\null } give the equivalences
\[
  N_{n+1}(\Sigma^{\mathrm{str}}A)
  \simeq\nu(\Sigma^{\mathrm{str}}A)
  \cong\Sigma^\Delta\bigl(\nu(A)\bigr)
  \simeq\Sigma^\Delta(N_nA)
  \simeq N_{n+1}(\Sigma A),
\]
natural in $A$ and compatible with the two endpoints.

\emph{Step~2: $\Sigma D\simeq\Sigma^{\mathrm{str}}D$ for $D\in\Gaunt_n$.}
The strict $(n+1)$-category $\Sigma^{\mathrm{str}}D$ is gaunt, because its hom categories are gaunt and $\Hom_{\Sigma^{\mathrm{str}}D}(+,-)=\varnothing$.
Let $a,b\in\{-,+\}$.
For every $A\in\Theta_n$, Step~1 and full faithfulness of $\Gaunt_{n+1}\hookrightarrow\Catn{n+1}$ (\lk{theorem.A.3.10}{Theorem\nobreakspace A.3.10\null }) give
\[
  \Map_{\partial c_1/}\bigl(\Sigma A,(\Sigma^{\mathrm{str}}D,a,b)\bigr)
  \simeq\Hom_{\partial c_1/}\bigl(\Sigma^{\mathrm{str}}A,(\Sigma^{\mathrm{str}}D,a,b)\bigr)
  \cong\Hom_{\Gaunt_n}\bigl(A,\Hom_{\Sigma^{\mathrm{str}}D}(a,b)\bigr),
\]
naturally in $A$ and $D$.
Since $\Theta_n$ is dense in $\Catn{n}$ (\lk{proposition.A.3.17}{Proposition\nobreakspace A.3.17\null }), the hom category of $\Sigma^{\mathrm{str}}D$ from $a$ to $b$ in the sense of \lk{section*.337}{Lemma\nobreakspace 4.1.2\null \nobreakspace\textup{{\textup  {(ii)}}\null }} is the strict one.
Let $\xi_D\colon\Sigma D\to\Sigma^{\mathrm{str}}D$ be the functor under $\partial c_1$ adjoint to $D\simeq\Hom_{\Sigma^{\mathrm{str}}D}(-,+)$, which is natural in $D$.
By \lk{equation.4.1}{Equation\nobreakspace 4.1\null } and \lk{proposition.4.1.4}{Proposition\nobreakspace 4.1.4\null }, $\xi_D$ is bijective on objects and induces equivalences on all four hom categories.
For $1\leq k\leq n+1$, the fibres of $\Map(c_k,-)\to\Map(\partial c_1,-)$ are the spaces of $(k-1)$-cells of these hom categories, because $c_k\simeq\Sigma c_{k-1}$ by Step~1.
Hence $\xi_D$ is an equivalence (\lk{section*.3079}{Theorem\nobreakspace A.3.8\null \nobreakspace\textup{{\textup  {(iii)}}\null }}).

\emph{Step~3: the globular formulas.}
A strict functor $\Sigma^{\mathrm{str}}D\to T$ consists of two objects $x,y$ of $T$ and a strict functor $D\to\Hom_T(x,y)$.
The $i$-faces, identities and $i$-composites of cells of $\Hom_T(x,y)$ are the $(i+1)$-faces, identities and $(i+1)$-composites of the corresponding cells of $T$.
Hence $\Sigma^{\mathrm{str}}$ shifts $c_k$, $\sigma_i^\epsilon$, $\walkingid$, $c_k\amalg_{c_i}c_k$, and $\nabla_{i,k}$ as stated.
By \lk{section*.58}{Lemma\nobreakspace 1.1.27\null \nobreakspace\textup{{\textup  {(ii)}}\null }}, $\partial c_0=\varnothing$ and $\partial c_k\simeq(\Sigma^{\mathrm{str}})^{k-1}(\{-,+\})$ for $k\geq1$, so $\Sigma\varnothing\simeq\partial c_1$ and $\Sigma\partial c_k\simeq\partial c_{k+1}$.
For $k\leq n$, the map $\partial c_k\to c_k$ is the inclusion of the strict subcategory generated by the faces $\sigma_i^\epsilon$ with $i<k$.
Its strict suspension is the inclusion of the subcategory of $c_{k+1}$ generated by the two endpoints and the faces $\sigma_{i+1}^\epsilon$ with $i<k$, which is $\partial c_{k+1}\to c_{k+1}$.
\end{proof}

\begin{lemma}[Undercategories create weakly contractible colimits]
\label{lem:opmol-bipointed-pushouts}
Let $\cC$ be an $\infty$-category and let $x\in\cC$.
Then the forgetful projection $\cC_{x/}\to\cC$ creates all colimits indexed by weakly contractible simplicial sets; in particular, it creates pushouts.
\end{lemma}
\begin{proof}[prf:opmol-bipointed-pushouts]
By \cite[{Proposition~4.3.6.1, \href{https://kerodon.net/tag/018F}{Tag\nobreakspace 018F}}]{Lur18}, the projection $\cC_{x/}\to\cC$ is a left fibration.
By \cite[{Corollary~7.1.7.4, \href{https://kerodon.net/tag/02KS}{Tag\nobreakspace 02KS}}]{Lur18}, every left fibration creates colimits indexed by weakly contractible simplicial sets.
Since the span category $1\leftarrow0\rightarrow2$ is weakly contractible, $\cC_{x/}\to\cC$ creates pushouts.
\end{proof}

\begin{lemma}[Suspension commutes with cell attachments]
\label{lem:opmol-suspension-attachments}
Let $n\geq0$.
Composing $\Sigma$ (\lk{definition.4.1.3}{Definition\nobreakspace 4.1.3\null }) with the forgetful functor $(\Catn{n+1})_{\partial c_1/}\to\Catn{n+1}$ preserves pushouts and satisfies, naturally in $E\in\Spa$ and $A\in\Catn{n}$,
\[
  \Sigma(E\times A)\simeq(E\times\Sigma A)\mathop{\amalg}_{E\times\partial c_1}\partial c_1.
\]
Consequently, $\Sigma E\simeq(\partial c_1)[\pi_E]$ in $(\Catn{1})_{\partial c_1/}$, where $\pi_E\colon E\to\Map(\partial c_1,\partial c_1)$ is constant at $\id_{\partial c_1}$.
Moreover, for every $1\leq k\leq n$, $B\in\Catn{n}$, and $\pi\colon E\to\Map(\partial c_k,B)$ (\lk{definition.2.1.1}{Definition\nobreakspace 2.1.1\null }),
\[
  \Sigma\bigl(B[\pi]\bigr)\simeq(\Sigma B)[\Sigma\pi]
  \qquad\text{in }(\Catn{n+1})_{\partial c_1/},
\]
where $\Sigma\pi\colon E\to\Map(\partial c_{k+1},\Sigma B)$ sends $e\mapsto\Sigma(\pi(e))$.
\end{lemma}
\begin{proof}[prf:opmol-suspension-attachments]
As a left adjoint (\lk{section*.337}{Lemma\nobreakspace 4.1.2\null \nobreakspace\textup{{\textup  {(ii)}}\null }}), $\Sigma\colon\Catn{n}\to(\Catn{n+1})_{\partial c_1/}$ preserves small colimits.
By \lk{lemma.4.1.6}{Lemma\nobreakspace 4.1.6\null }, the forgetful functor $(\Catn{n+1})_{\partial c_1/}\to\Catn{n+1}$ preserves pushouts, so the composite preserves pushouts.
For $E\in\Spa$, $A\in\Catn{n}$, and $(Y,x_-,x_+)\in(\Catn{n+1})_{\partial c_1/}$, the adjunctions of \lk{section*.337}{Lemma\nobreakspace 4.1.2\null \nobreakspace\textup{{\textup  {(ii)}}\null }} and \lk{lemma.1.1.9}{Lemma\nobreakspace 1.1.9\null } together with \cite[{Corollary~4.6.8.18, \href{https://kerodon.net/tag/02R3}{Tag\nobreakspace 02R3}}]{Lur18} give
\begin{equations*}[rL]
  \Map_{\partial c_1/}\bigl(\Sigma(E\times A),Y\bigr)
  &\simeq\Map_{\Spa}\bigl(E,\Map_{\partial c_1/}(\Sigma A,Y)\bigr)\\
  &\simeq\fib_{\const_{(x_-,x_+)}}\bigl(\Map(E\times\Sigma A,Y)\to\Map(E\times\partial c_1,Y)\bigr)\\
  &\simeq\Map_{\partial c_1/}\bigl((E\times\Sigma A)\amalg_{E\times\partial c_1}\partial c_1,\,Y\bigr),
\end{equations*}
yielding the tensor formula by Yoneda and $\Sigma E\simeq(\partial c_1)[\pi_E]$ at $A=c_0$.
For $1\leq k\leq n$ and $\pi\colon E\to\Map(\partial c_k,B)$, consider the diagram
\[
  \dg{52}{206.19016pt}{25.95459pt}{25.95459pt}
\]
The left square and outer rectangle are pushouts by \lk{lemma.4.1.5}{Lemma\nobreakspace 4.1.5\null } and the tensor formula.
Hence the right square is a pushout, and pushout pasting with $\Sigma(B[\pi])\simeq\Sigma B\amalg_{\Sigma(E\times\partial c_k)}\Sigma(E\times c_k)$ under $\partial c_1$ gives $\Sigma(B[\pi])\simeq(\Sigma B)[\Sigma\pi]$.
\end{proof}

\begin{proposition}[Suspension preserves and reflects active and inert functors]
\label{prop:opmol-suspension-act-inert}
For every $n\geq0$, suspension $\Sigma\colon\Catn{n}\to\Catn{n+1}$ (\lk{definition.4.1.3}{Definition\nobreakspace 4.1.3\null }) preserves and reflects active functors and inert functors.
\end{proposition}
\begin{proof}[prf:opmol-suspension-act-inert]
\emph{Step~1: fibrewise orthogonality.}
Let $f\colon C\to D$ in $\Catn{n}$ and $g\colon X\to Y$ in $\Catn{n+1}$; we show that $(\Sigma f)\perp g$ if and only if $f\perp\Hom_g(x_-,x_+)$ for every $(x_-,x_+)\in\Map(\partial c_1,X)$.
Precomposition along $\partial c_1\to\Sigma C\xrightarrow{\Sigma f}\Sigma D$ places the orthogonality square \lk{equation.1.3}{Equation\nobreakspace 1.3\null } for $\Sigma f$ and $g$ over $\Map(\partial c_1,g)$ with horizontal identities.
By fibrewise detection and slice fibres (\cite[{Corollary~5.1.6.4, \href{https://kerodon.net/tag/01VE}{Tag\nobreakspace 01VE}}]{Lur18}, \cite[{Corollary~4.6.8.18, \href{https://kerodon.net/tag/02R3}{Tag\nobreakspace 02R3}}]{Lur18}, \lk{section*.337}{Lemma\nobreakspace 4.1.2\null \nobreakspace\textup{{\textup  {(ii)}}\null }}), this square is cartesian if and only if for every $(x_-,x_+)\in\Map(\partial c_1,X)$ the orthogonality square for $f$ and $\Hom_g\colon\Hom_X(x_-,x_+)\to\Hom_Y(g(x_-),g(x_+))$ is cartesian.

\emph{Step~2: homs of inert functors are inert, and $\Sigma$ preserves active functors.}
Let $g\colon X\inertto Y$ be inert in $\Catn{n+1}$ and let $x_-,x_+\in\Map(c_0,X)$.
For every $s\in S_n$ we have $\Sigma s\in S_{n+1}$ (\lk{lemma.4.1.5}{Lemma\nobreakspace 4.1.5\null }), hence $(\Sigma s)\perp g$ (\lk{definition.1.2.11}{Definition\nobreakspace 1.2.11\null }), so Step~1 gives $s\perp\Hom_g(x_-,x_+)$; thus $\Hom_g(x_-,x_+)\in\Inert$.
Consequently, if $f\in\Act$, then $f\perp\Hom_g(x_-,x_+)$ for all such $g$ and $(x_-,x_+)$, and Step~1 gives $(\Sigma f)\perp g$; hence $\Sigma f\in\Act$.

\emph{Step~3: $\Sigma$ preserves inert functors.}
Let $f\colon C\inertto D$ be inert in $\Catn{n}$.
We verify $s\perp(\Sigma f)$ for every $s\in S_{n+1}$ (\lk{definition.1.2.11}{Definition\nobreakspace 1.2.11\null }, \lk{lemma.1.2.10}{Lemma\nobreakspace 1.2.10\null }).
By \lk{equation.4.1}{Equation\nobreakspace 4.1\null } (\lk{section*.336}{Lemma\nobreakspace 4.1.2\null \nobreakspace\textup{{\textup  {(i)}}\null }}) in degree~$0$, we have $\Map(c_0,\Sigma Z)\simeq\{-,+\}$ for every $Z\in\Catn{n}$ (including $n=0$ and $Z=\varnothing$).
Since $\Sigma f$ is a morphism in $(\Catn{n+1})_{\partial c_1/}$, it induces $\Map(c_0,\Sigma f)\simeq\id_{\{-,+\}}$.
Moreover, for every $1\leq k\leq n+1$, writing $\varnothing=\iota(\varnothing_{\Spa})$ (\lk{section*.70}{Lemma\nobreakspace 1.1.29\null \nobreakspace\textup{{\textup  {(i)}}\null }}) yields $\Map_{\Catn{n}}(c_{k-1},\varnothing)\simeq\Map_{\Catn{n}}(c_0,\varnothing)\simeq\varnothing$ by \lk{section*.61}{Proposition\nobreakspace 1.1.28\null \nobreakspace\textup{{\textup  {(ii)}}\null }}.
We partition $S_{n+1}$ into three families:
\begin{enumerate}[label=\textup{(\arabic*)}]
  \item \emph{Suspended generators $s=\Sigma s'$ with $s'\in S_n$.}
  This family is empty when $n=0$; for $n\geq1$, \lk{lemma.4.1.5}{Lemma\nobreakspace 4.1.5\null } identifies it with all $\walkingid\colon c_k\to c_{k-1}$ ($2\leq k\leq n+1$) and all $\nabla_{i,k}$ ($1\leq i<k\leq n+1$).
  By Step~1, $(\Sigma s')\perp(\Sigma f)$ holds if and only if $s'\perp\Hom_{\Sigma f}(x_-,x_+)$ for every $(x_-,x_+)\in\{-,+\}^2$.
  By \lk{proposition.4.1.4}{Proposition\nobreakspace 4.1.4\null }, $\Hom_{\Sigma f}(x_-,x_+)$ is $f$ for $(-,+)$, $\id_{\{\bullet\}}$ for $(-,-)$ and $(+,+)$, and $\id_\varnothing$ for $(+,-)$.
  Since $f$ and all identities belong to $\Inert$ (\lk{proposition.1.2.15}{Proposition\nobreakspace 1.2.15\null }), we obtain $(\Sigma s')\perp(\Sigma f)$.
  \item \emph{The $1$-dimensional unit $s=(\walkingid\colon c_1\to c_0)$.}
  For $\epsilon\in\{-,+\}$, \lk{section*.64}{Proposition\nobreakspace 1.1.28\null \nobreakspace\textup{{\textup  {(iii)}}\null }\nobreakspace\textup{{\textup  {(b)}}\null }} gives $\walkingid\circ\sigma_0^\epsilon=\id_{c_0}$, so precomposition with $(\sigma_0^-,\sigma_0^+)\colon\partial c_1\to c_1$ places \lk{equation.1.3}{Equation\nobreakspace 1.3\null } for $\walkingid$ and $\Sigma f$ over $\{-,+\}^2$, with the diagonal $\Delta\colon\{-,+\}\to\{-,+\}^2$ on the left column.
  Since $c_1\simeq\Sigma c_0$ (\lk{lemma.4.1.5}{Lemma\nobreakspace 4.1.5\null }), the fibre over $(x_-,x_+)\in\{-,+\}^2$ is
  \[
    \dg{53}{244.95923pt}{29.85274pt}{29.85274pt}
  \]
  When $x_-=x_+$, both $\fib_{(x_-,x_+)}(\Delta)\simeq\ast$ and $\Map_{\Catn{n}}(c_0,\Hom_{\Sigma Z}(x_-,x_+))\simeq\Map_{\Catn{n}}(c_0,\{\bullet\})\simeq\ast$ (\lk{proposition.4.1.4}{Proposition\nobreakspace 4.1.4\null }), so the fibre square is a square of terminal spaces.
  When $x_-\neq x_+$, $\fib_{(x_-,x_+)}(\Delta)=\varnothing$, and every square in $\Spa$ with empty left column is cartesian by universality of colimits in $\Spa$ \cite[{Corollary~7.7.3.23, \href{https://kerodon.net/tag/05V5}{Tag\nobreakspace 05V5}}]{Lur18}.
  Hence $\walkingid\perp(\Sigma f)$.
  \item \emph{The walking $0$-compositions $s=(\nabla_{0,k}\colon c_k\to c_k\amalg_{c_0}c_k)$ for $1\leq k\leq n+1$.}
  When $n=0$, this consists solely of $k=1$.
  By \lk{section*.65}{Proposition\nobreakspace 1.1.28\null \nobreakspace\textup{{\textup  {(iii)}}\null }\nobreakspace\textup{{\textup  {(c)}}\null }}, $\nabla_{0,k}\circ\sigma_0^-=\mathrm{in}_1\circ\sigma_0^-$ and $\nabla_{0,k}\circ\sigma_0^+=\mathrm{in}_2\circ\sigma_0^+$.
  Precomposition with these outer endpoint inclusions places \lk{equation.1.3}{Equation\nobreakspace 1.3\null } for $\nabla_{0,k}$ and $\Sigma f$ over $\{-,+\}^2$.
  Put $M=\Map_{\Catn{n}}(c_{k-1},-)\colon\Catn{n}\to\Spa$, so that $M(\varnothing)=\varnothing$.
  Let $Z\in\{C,D\}$ and fix $(x_0,x_2)\in\{-,+\}^2$.
  Because $c_k\simeq\Sigma c_{k-1}$ (\lk{lemma.4.1.5}{Lemma\nobreakspace 4.1.5\null }), the right column of the $(x_0,x_2)$-fibre is $\Map_{\Catn{n}}(c_{k-1},\Hom_{\Sigma f}(x_0,x_2))$ (\lk{section*.337}{Lemma\nobreakspace 4.1.2\null \nobreakspace\textup{{\textup  {(ii)}}\null }}).
  On the left column, decomposing $\Map(c_k\amalg_{c_0}c_k,\Sigma Z)\simeq\Map(c_k,\Sigma Z)\times_{\{-,+\}}\Map(c_k,\Sigma Z)$ over the middle vertex $x_1\in\{-,+\}$ by universality of colimits in $\Spa$ \cite[{Corollary~7.7.3.23, \href{https://kerodon.net/tag/05V5}{Tag\nobreakspace 05V5}}]{Lur18} identifies the $(x_0,x_2)$-fibre of $\Map(c_k\amalg_{c_0}c_k,\Sigma Z)$ with
  \[
    \coprod_{x_1\in\{-,+\}}
    \Map_{\Catn{n}}\bigl(c_{k-1},\Hom_{\Sigma Z}(x_0,x_1)\bigr)
    \times
    \Map_{\Catn{n}}\bigl(c_{k-1},\Hom_{\Sigma Z}(x_1,x_2)\bigr).
  \]
  Using \lk{proposition.4.1.4}{Proposition\nobreakspace 4.1.4\null } and $\Map_{\Catn{n}}(c_{k-1},\varnothing)=\varnothing$, we evaluate all four pairs $(x_0,x_2)$:
  \begin{enumerate}[label=\textup{(\alph*)}]
    \item For $(x_0,x_2)=(+,-)$, every corner is $\varnothing$, so the fibre square is cartesian.
    \item For $(x_0,x_2)=(-,-)$ or $(+,+)$, the unique nonempty summand has $x_1=x_0=x_2$ and every corner is $\ast$, so the fibre square is cartesian.
    \item For $(x_0,x_2)=(-,+)$, the two summands $x_1=-$ and $x_1=+$ are $\ast\times M(Z)\simeq M(Z)$ and $M(Z)\times\ast\simeq M(Z)$, respectively.
    The retraction $r_{0,k}^-=(\sigma_0^-\walkingid^k,\id_{c_k})$ induces an equivalence $(r_{0,k}^-)^*\colon M(Z)\xrightarrow{\simeq}\ast\times M(Z)$ onto the $x_1=-$ summand, with $\mathrm{in}_2^*\circ(r_{0,k}^-)^*=\id_{M(Z)}$.
    The relation $r_{0,k}^-\circ\nabla_{0,k}=\id_{c_k}$ (\lk{section*.66}{Proposition\nobreakspace 1.1.28\null \nobreakspace\textup{{\textup  {(iii)}}\null }\nobreakspace\textup{{\textup  {(d)}}\null }}) therefore identifies $\nabla_{0,k}^*$ on that summand with $\id_{M(Z)}$.
    Likewise, $r_{0,k}^+\circ\nabla_{0,k}=\id_{c_k}$ (\lk{section*.66}{Proposition\nobreakspace 1.1.28\null \nobreakspace\textup{{\textup  {(iii)}}\null }\nobreakspace\textup{{\textup  {(d)}}\null }}) identifies $\nabla_{0,k}^*$ on the $x_1=+$ summand with $\id_{M(Z)}$.
    Thus the $(-,+)$-fibre of \lk{equation.1.3}{Equation\nobreakspace 1.3\null } is the fold-map square in $\Spa$,
    \[
      \dg{54}{153.61812pt}{29.16516pt}{29.16516pt}
    \]
    which is cartesian for every map $M(f)$ (including $C=\varnothing$) by universality of colimits in $\Spa$ \cite[{Corollary~7.7.3.23, \href{https://kerodon.net/tag/05V5}{Tag\nobreakspace 05V5}}]{Lur18}.
  \end{enumerate}
  Hence $\nabla_{0,k}\perp(\Sigma f)$ for every $1\leq k\leq n+1$.
\end{enumerate}
Therefore $\Sigma f\in\Inert$.

\emph{Step~4: $\Sigma$ reflects active and inert functors.}
Let $f\colon C\to D$ in $\Catn{n}$.
If $\Sigma f\in\Inert$, then $f\simeq\Hom_{\Sigma f}(-,+)\in\Inert$ by Step~2 and \lk{proposition.4.1.4}{Proposition\nobreakspace 4.1.4\null }.
If $\Sigma f\in\Act$, then for every $h\in\Inert$ in $\Catn{n}$ we have $\Sigma h\in\Inert$ by Step~3, hence $(\Sigma f)\perp(\Sigma h)$; passing to the $(-,+)$-fibre via Step~1 and \lk{proposition.4.1.4}{Proposition\nobreakspace 4.1.4\null } gives $f\perp h$, so $f\in\Act$.
\end{proof}

\begin{proposition}[Free suspensions are detected by endpoint conditions]
\label{prop:opmol-suspension-free-image}
Let $n\geq0$ and let $(P,b)\in(\Free_{n+1})_{\partial c_1/}$.
The following conditions are equivalent:
\begin{enumerate}[label=\textup{(\roman*)}]
  \item\ilb{item:opmol-suspension-free-image-cat}
  There exists $C\in\Catn{n}$ with $(P,b)\simeq\Sigma C$ in $(\Catn{n+1})_{\partial c_1/}$.
  \item\ilb{item:opmol-suspension-free-image-free}
  There exists $Q\in\Free_n$ with $(P,b)\simeq\Sigma Q$ in $(\Catn{n+1})_{\partial c_1/}$.
  \item\ilb{item:opmol-suspension-free-image-endpoints}
  The bipointing $b$ induces an equivalence $\{-,+\}\xrightarrow{\simeq}\Gen_0(P)$, and for every $1\leq k\leq n+1$ the composite (\lk{definition.2.1.8}{Definition\nobreakspace 2.1.8\null })
  \[
    \Gen_k(P)\xrightarrow{\ \gamma_{\Gen(P),k}\ }\Map(c_k,P)\xrightarrow{\ (\sigma_0^-,\sigma_0^+)^*\ }\Map(\partial c_1,P)\simeq\{-,+\}^2
  \]
  factors through $\{(-,+)\}$.
\end{enumerate}
\end{proposition}
\begin{proof}[prf:opmol-suspension-free-image]
The implication \lk{section*.345}{\textup{{\textup  {(ii)}}\null }}$\Rightarrow$\lk{section*.344}{\textup{{\textup  {(i)}}\null }} is tautological.

\emph{\lk{section*.344}{\textup{{\textup  {(i)}}\null }}$\Rightarrow$\lk{section*.346}{\textup{{\textup  {(iii)}}\null }}.}
Assume $(P,b)\simeq\Sigma C$ for some $C\in\Catn{n}$.
By \lk{section*.336}{Lemma\nobreakspace 4.1.2\null \nobreakspace\textup{{\textup  {(i)}}\null }} and \lk{corollary.2.4.1}{Corollary\nobreakspace 2.4.1\null }, $b$ induces $\{-,+\}\xrightarrow{\simeq}\Gen_0(P)$.
For every $1\leq k\leq n+1$, by \lk{section*.337}{Lemma\nobreakspace 4.1.2\null \nobreakspace\textup{{\textup  {(ii)}}\null }}, \lk{proposition.4.1.4}{Proposition\nobreakspace 4.1.4\null }, and \lk{lemma.4.1.5}{Lemma\nobreakspace 4.1.5\null }, the $(-,-)$- and $(+,+)$-fibres of $\Map(c_k,P)\to\{-,+\}^2$ are $\{1^k_\pm\}$ and the $(+,-)$-fibre is empty.
The generating $k$-cells of $P$ are primitive in $P_{\leq k}$ (\lk{proposition.2.5.3}{Proposition\nobreakspace 2.5.3\null }, \lk{corollary.2.4.1}{Corollary\nobreakspace 2.4.1\null }), hence are not identities there (\lk{definition.2.5.2}{Definition\nobreakspace 2.5.2\null }).
The counit $P_{\leq k}\to P$ induces equivalences on $(k-1)$-cells and $k$-cells (\lk{section*.72}{Lemma\nobreakspace 1.1.29\null \nobreakspace\textup{{\textup  {(iii)}}\null }}), so they are not identities in $P$ either.
Hence $\gamma_{\Gen(P),k}$ takes values in the $(-,+)$-fibre, and $(\sigma_0^-,\sigma_0^+)^*\circ\gamma_{\Gen(P),k}$ factors through $\{(-,+)\}$.

\emph{\lk{section*.346}{\textup{{\textup  {(iii)}}\null }}$\Rightarrow$\lk{section*.345}{\textup{{\textup  {(ii)}}\null }}.}
Assuming~\lk{section*.346}{\textup{{\textup  {(iii)}}\null }}, we build $Q_m\in\Free_m$ with $(P_{\leq m+1},b)\simeq\Sigma Q_m$ in $(\Catn{m+1})_{\partial c_1/}$ by induction on $0\leq m\leq n$:
\begin{enumerate}[label=\textup{(\arabic*)}]
  \item For $m=0$, $b$ induces $P_{\leq0}\simeq\partial c_1$ (\lk{corollary.2.4.1}{Corollary\nobreakspace 2.4.1\null }), and~\lk{section*.346}{\textup{{\textup  {(iii)}}\null }} identifies the attaching map $\partial_1$ with $\pi_{\Gen_1(P)}$, so $(P_{\leq1},b)\simeq\Sigma(\Gen_1(P))$ (\lk{lemma.4.1.7}{Lemma\nobreakspace 4.1.7\null }).
  \item For $m\geq1$, given $(P_{\leq m},b)\simeq\Sigma Q_{m-1}$, the attaching map
  \[
    \partial_{m+1}\colon\Gen_{m+1}(P)\longrightarrow\Map(\partial c_{m+1},\Sigma Q_{m-1})
  \]
  factors through the $(-,+)$-fibre $\Map_{\partial c_1/}(\Sigma\partial c_m,\Sigma Q_{m-1})\simeq\Map(\partial c_m,Q_{m-1})$ (\lk{section*.63}{Proposition\nobreakspace 1.1.28\null \nobreakspace\textup{{\textup  {(iii)}}\null }\nobreakspace\textup{{\textup  {(a)}}\null }}, \lk{section*.337}{Lemma\nobreakspace 4.1.2\null \nobreakspace\textup{{\textup  {(ii)}}\null }}, \lk{proposition.4.1.4}{Proposition\nobreakspace 4.1.4\null }, \lk{lemma.4.1.5}{Lemma\nobreakspace 4.1.5\null }, \cite[{Corollary~4.6.8.18, \href{https://kerodon.net/tag/02R3}{Tag\nobreakspace 02R3}}]{Lur18}).
  Hence $\partial_{m+1}\simeq\Sigma\pi$ for a map $\pi\colon\Gen_{m+1}(P)\to\Map(\partial c_m,Q_{m-1})$, and \lk{lemma.4.1.7}{Lemma\nobreakspace 4.1.7\null } yields $(P_{\leq m+1},b)\simeq\Sigma(Q_{m-1}[\pi])$.
\end{enumerate}
Setting $m=n$ gives $(P,b)\simeq\Sigma Q_n$ with $Q_n\in\Free_n$.
\end{proof}

\begin{proposition}[Suspension preserves and reflects free categories and shifts generators]
\label{prop:opmol-suspension-free}
Let $n\geq0$.
Suspension $\Sigma\colon\Catn{n}\to\Catn{n+1}$ (\lk{definition.4.1.3}{Definition\nobreakspace 4.1.3\null }) preserves and reflects free categories, and for every $C\in\Free_n$,
\[
  \Gen_0(\Sigma C)\simeq\{-,+\},
  \qquad
  \Gen_{k+1}(\Sigma C)\simeq\Gen_k(C)
  \qquad(0\leq k\leq n).
\]
\end{proposition}
\begin{proof}[prf:opmol-suspension-free]
We first prove by induction on $n\geq0$ that $\Sigma$ preserves free categories with the asserted generator spaces.
When $n=0$, for every $E\in\Spa=\Free_0$, \lk{lemma.4.1.7}{Lemma\nobreakspace 4.1.7\null } gives $\Sigma E\simeq(\partial c_1)[\pi_E]\in\Free_1$, with $\Gen_0(\Sigma E)\simeq\{-,+\}$ and $\Gen_1(\Sigma E)\simeq E$.
When $n\geq1$, for every $X\in\Cpd_n$, \lk{lemma.4.1.7}{Lemma\nobreakspace 4.1.7\null } and \lk{definition.2.1.2}{Definition\nobreakspace 2.1.2\null } give
\[
  \Sigma(\Free X)=\Sigma\bigl(\Free(X_{\leq n-1})[\partial_n]\bigr)
  \;\simeq\;\bigl(\Sigma\Free(X_{\leq n-1})\bigr)[\Sigma\partial_n]\in\Free_{n+1},
\]
with $\Gen_0(\Sigma\Free X)\simeq\{-,+\}$ and $\Gen_{k+1}(\Sigma\Free X)\simeq\Gen_k(X)$ for $0\leq k\leq n$.

For reflection, let $C\in\Catn{n}$ and suppose that $\Sigma C\in\Free_{n+1}$.
By \lk{proposition.4.1.9}{Proposition\nobreakspace 4.1.9\null }, there exists $Q\in\Free_n$ with $\Sigma C\simeq\Sigma Q$ in $(\Catn{n+1})_{\partial c_1/}$.
Full faithfulness of $\Sigma$ (\lk{proposition.4.1.4}{Proposition\nobreakspace 4.1.4\null }) yields $C\simeq Q\in\Free_n$.
\end{proof}

\begin{proposition}[Suspension of molecules]
\label{prop:opmol-suspension}
Let $n\geq0$.
The suspension functor $\Sigma$ (\lk{definition.4.1.3}{Definition\nobreakspace 4.1.3\null }) restricts to functors $\Sigma\colon\Mol(D)\to\Mol(\Sigma D)$ ($D\in\Free_n$), $\Sigma\colon\Mol_n\to\Mol_{n+1}$, and $\Sigma\colon\partial\Mol_n\to\partial\Mol_{n+1}$ sending $(c_n\xactto[p]P)\mapsto(c_{n+1}\xactto[\Sigma p]\Sigma P)$.
These functors carry atoms to atoms, satisfying $\Sigma(\At B)\simeq\At(\Sigma B)$, shift compositions via $\Sigma(Q\circ_iP)\simeq\Sigma Q\circ_{i+1}\Sigma P$ for $0\leq i<n$, commute with identity extension via $\Sigma\walkingid^*\simeq\walkingid^*\Sigma$ for $n\geq1$, and shift faces:
\[
  \partial_{i+1}^\pm\circ\Sigma\simeq\Sigma\circ\partial_i^\pm\quad(0\leq i<n),
  \qquad
  \partial\circ\Sigma\simeq\Sigma\circ\partial,
  \qquad
  \partial_0^\pm(\Sigma P)\simeq c_0.
\]
\end{proposition}
\begin{proof}[prf:opmol-suspension]
Since $\Sigma$ carries $\Free_n$ into $\Free_{n+1}$ (\lk{proposition.4.1.10}{Proposition\nobreakspace 4.1.10\null }), preserves $\Act$ (\lk{proposition.4.1.8}{Proposition\nobreakspace 4.1.8\null }), and sends $c_n\mapsto c_{n+1}$ and $\partial c_n\mapsto\partial c_{n+1}$ (\lk{lemma.4.1.5}{Lemma\nobreakspace 4.1.5\null }), it restricts to $\Mol(D)\to\Mol(\Sigma D)$, $\Mol_n\to\Mol_{n+1}$, and $\partial\Mol_n\to\partial\Mol_{n+1}$ (\lk{definition.3.1.1}{Definition\nobreakspace 3.1.1\null }).
Pushout preservation (\lk{lemma.4.1.7}{Lemma\nobreakspace 4.1.7\null }) gives $\Sigma(\At B)\simeq\At(\Sigma B)$ (\lk{definition.3.3.1}{Definition\nobreakspace 3.3.1\null }) and $\Sigma(Q\circ_iP)\simeq\Sigma Q\circ_{i+1}\Sigma P$ (\lk{section*.277}{Theorem\nobreakspace 3.2.3\null \nobreakspace\textup{{\textup  {(iii)}}\null }}).
Because $\Sigma$ preserves $\Act$ and $\Inert$ (\lk{proposition.4.1.8}{Proposition\nobreakspace 4.1.8\null }), we have $\Sigma\circ g^!\simeq(\Sigma g)^!\circ\Sigma$ for every morphism $g$ of $\Free_n$ (\lk{lemma.3.1.3}{Lemma\nobreakspace 3.1.3\null }, \lk{definition.3.1.4}{Definition\nobreakspace 3.1.4\null }).
Specializing to $g=\sigma_i^\epsilon$, $g=(\partial c_n\to c_n)$, and $g=\walkingid$ (\lk{lemma.4.1.5}{Lemma\nobreakspace 4.1.5\null }) yields $\partial_{i+1}^\pm\circ\Sigma\simeq\Sigma\circ\partial_i^\pm$, $\partial\circ\Sigma\simeq\Sigma\circ\partial$, and $\Sigma\walkingid^*\simeq\walkingid^*\Sigma$.
Finally, $\partial_0^\pm(\Sigma P)\simeq c_0$ because $\Mol_0\simeq\ast$ (\lk{lemma.3.1.18}{Lemma\nobreakspace 3.1.18\null }).
\end{proof}

\begin{proposition}[Suspension is fully faithful on molecules]
\label{prop:opmol-suspension-fully-faithful}
For every $n\geq0$ and every $D\in\Free_n$, the functor $\Sigma\colon\Mol(D)\to\Mol(\Sigma D)$ of \lk{proposition.4.1.11}{Proposition\nobreakspace 4.1.11\null } is fully faithful.
In particular, $\Sigma\colon\Mol_n\hookrightarrow\Mol_{n+1}$ is fully faithful, and for every $P\in\Mol_n$,
\[
  \Aut_{\Mol_{n+1}}(\Sigma P)\simeq\Aut_{\Mol_n}(P).
\]
\end{proposition}
\begin{proof}[prf:opmol-suspension-fully-faithful]
Let $(E,a),(F,b)\in\Mol(D)$, and let $u_D\colon\partial c_1\to\Sigma D$ and $u_F\colon\partial c_1\to\Sigma F$ be the canonical bipointings, so that $u_D^*(\Sigma b)\simeq u_F$.
Pullback pasting along $\Map(\Sigma E,\Sigma F)\xrightarrow{(\Sigma a)^*}\Map(\Sigma D,\Sigma F)\xrightarrow{u_D^*}\Map(\partial c_1,\Sigma F)$ over $u_F$ (\cite[{Proposition~7.6.2.40, \href{https://kerodon.net/tag/03FZ}{Tag\nobreakspace 03FZ}}]{Lur18}, \cite[{Corollary~4.6.8.18, \href{https://kerodon.net/tag/02R3}{Tag\nobreakspace 02R3}}]{Lur18}) and full faithfulness of $\Sigma$ (\lk{proposition.4.1.4}{Proposition\nobreakspace 4.1.4\null }) give
\begin{equations*}[rL]
  &\Map_{\Mol(\Sigma D)}\bigl((\Sigma E,\Sigma a),(\Sigma F,\Sigma b)\bigr)\\
  &\qquad\simeq\fib_{\Sigma b}\bigl((\Sigma a)^*\colon\Map_{\partial c_1/}(\Sigma E,\Sigma F)\to\Map_{\partial c_1/}(\Sigma D,\Sigma F)\bigr)\\
  &\qquad\simeq\fib_b\bigl(a^*\colon\Map(E,F)\to\Map(D,F)\bigr)
  \simeq\Map_{\Mol(D)}\bigl((E,a),(F,b)\bigr).
\end{equations*}
Taking $D=c_n$ gives full faithfulness on $\Mol_n$ and $\Aut_{\Mol_{n+1}}(\Sigma P)\simeq\Aut_{\Mol_n}(P)$.
\end{proof}

\begin{corollary}[The CW dimension bound is sharp in every degree]
\label{cor:opmol-dimension-bound-sharp}
Let $n\geq1$ and $0\leq k<n$.
Then some $n$-atom $P\in\Mol_n$ attains the bound $\dim\Gen_k(P)\leq n-k-1$ of \lk{section*.321}{Theorem\nobreakspace 3.4.7\null \nobreakspace\textup{{\textup  {(i)}}\null }}: $P=\Sigma^k\mathsf b_{n-k}$ for $0\leq k\leq n-2$ (\lk{example.3.6.3}{Example\nobreakspace 3.6.3\null }), and $P=c_n$ for $k=n-1$.
Moreover, for $n\geq2$ and $0\leq k\leq n-2$, we have $\Aut_{\Mol_n}(\Sigma^k\mathsf b_{n-k})\simeq\ast$ and
\[
  \Gen_j(\Sigma^k\mathsf b_{n-k})\simeq
  \left\{\begin{equations*}[l'l][t]
    \{-,+\} & 0\leq j<k,\\
    S^{n-k-1} & j=k,\\
    \varnothing & k<j<n,\\
    \ast & j=n.
  \end{equations*}\right.
\]
\end{corollary}
\begin{proof}[prf:opmol-dimension-bound-sharp]
For $n\geq2$ and $0\leq k\leq n-2$, applying \lk{proposition.4.1.10}{Proposition\nobreakspace 4.1.10\null }, \lk{proposition.4.1.11}{Proposition\nobreakspace 4.1.11\null }, and \lk{proposition.4.1.12}{Proposition\nobreakspace 4.1.12\null } $k$ times to $\mathsf b_{n-k}$ (\lk{example.3.6.3}{Example\nobreakspace 3.6.3\null }) shows that $\Sigma^k\mathsf b_{n-k}$ is an $n$-atom with $\Aut_{\Mol_n}(\Sigma^k\mathsf b_{n-k})\simeq\ast$ and the stated generator spaces, attaining $\dim\Gen_k(\Sigma^k\mathsf b_{n-k})=\dim S^{n-k-1}=n-k-1$.
For $k=n-1$ ($n\geq1$), $c_n\simeq\Sigma^{n-1}c_1\simeq\Sigma^nc_0$ (\lk{lemma.4.1.5}{Lemma\nobreakspace 4.1.5\null }) has $\Gen_{n-1}(c_n)\simeq\{-,+\}$ (\lk{proposition.4.1.10}{Proposition\nobreakspace 4.1.10\null }), attaining dimension~$0$.
\end{proof}

\begin{proposition}[The essential image of suspension]
\label{prop:opmol-suspension-image}
Let $n\geq0$, let $(P,p)\in\Mol_{n+1}$, and let $b=(p\sigma_0^-,p\sigma_0^+)\colon\partial c_1\to P$ be the endpoint bipointing.
The following conditions are equivalent:
\begin{enumerate}[label=\textup{(\roman*)}]
  \item\ilb{item:opmol-suspension-image-membership-essential}
  $(P,p)$ lies in the essential image of $\Sigma\colon\Mol_n\hookrightarrow\Mol_{n+1}$ (\lk{proposition.4.1.12}{Proposition\nobreakspace 4.1.12\null });
  \item\ilb{item:opmol-suspension-image-two-object-mapping-category-characterization}
  $b$ induces an equivalence $\{-,+\}\xrightarrow{\simeq}\Gen_0(P)$, and
  \[
    \Hom_P(-,-)\simeq\{\bullet\},
    \qquad
    \Hom_P(+,+)\simeq\{\bullet\},
    \qquad
    \Hom_P(+,-)=\varnothing;
  \]
  \item\ilb{item:opmol-suspension-image-generator-boundary-characterization}
  $b$ induces an equivalence $\{-,+\}\xrightarrow{\simeq}\Gen_0(P)$, and for every $1\leq k\leq n+1$ the composite
  \[
    \Gen_k(P)\xrightarrow{\ \gamma_{\Gen(P),k}\ }\Map(c_k,P)\xrightarrow{\ (\sigma_0^-,\sigma_0^+)^*\ }\Map(\partial c_1,P)\simeq\{-,+\}^2
  \]
  factors through $\{(-,+)\}$.
\end{enumerate}
For $n=0$, each of \lk{section*.352}{\textup{{\textup  {(i)}}\null }}--\lk{section*.354}{\textup{{\textup  {(iii)}}\null }} is moreover equivalent to the single condition that $b$ induces $\{-,+\}\xrightarrow{\simeq}\Gen_0(P)$.
\end{proposition}
\begin{proof}[prf:opmol-suspension-image]
\emph{\lk{section*.352}{\textup{{\textup  {(i)}}\null }}$\Rightarrow$\lk{section*.353}{\textup{{\textup  {(ii)}}\null }}.}
This follows from \lk{proposition.4.1.10}{Proposition\nobreakspace 4.1.10\null } and \lk{proposition.4.1.4}{Proposition\nobreakspace 4.1.4\null }.

\emph{\lk{section*.353}{\textup{{\textup  {(ii)}}\null }}$\Rightarrow$\lk{section*.352}{\textup{{\textup  {(i)}}\null }}.}
Put $Q=\Hom_P(-,+)\in\Catn{n}$ and let $\xi\colon\Sigma Q\to P$ be the counit of $\Sigma\dashv\Hom_{(-)}(-,+)$ in $(\Catn{n+1})_{\partial c_1/}$ (\lk{section*.337}{Lemma\nobreakspace 4.1.2\null \nobreakspace\textup{{\textup  {(ii)}}\null }}).
The map $\Map(c_0,\xi)$ is the equivalence $\{-,+\}\xrightarrow{b}\Gen_0(P)\simeq\Map(c_0,P)$ (\lk{corollary.2.4.1}{Corollary\nobreakspace 2.4.1\null }).
Let $1\leq k\leq n+1$ and $(x_-,x_+)\in\{-,+\}^2$.
The fibre of $\Map(c_k,\xi)$ over $(x_-,x_+)$ is $\Map(c_{k-1},\Hom_\xi(x_-,x_+))$ (\lk{section*.337}{Lemma\nobreakspace 4.1.2\null \nobreakspace\textup{{\textup  {(ii)}}\null }}, \lk{lemma.4.1.5}{Lemma\nobreakspace 4.1.5\null }).
For $(x_-,x_+)\neq(-,+)$, it is an equivalence by~\lk{section*.353}{\textup{{\textup  {(ii)}}\null }} and \lk{proposition.4.1.4}{Proposition\nobreakspace 4.1.4\null }.
For $(x_-,x_+)=(-,+)$, the counit $\xi$ is adjoint to $\id_Q$, so the composite of the unit $Q\to\Hom_{\Sigma Q}(-,+)$ with $\Hom_\xi(-,+)$ is $\id_Q$ \cite[{Corollary~6.2.6.5, \href{https://kerodon.net/tag/02FX}{Tag\nobreakspace 02FX}}]{Lur18}.
Since the unit is an equivalence (\lk{proposition.4.1.4}{Proposition\nobreakspace 4.1.4\null }), so is $\Hom_\xi(-,+)$.
Hence $\xi\colon\Sigma Q\xrightarrow{\simeq}P$ (\lk{section*.3079}{Theorem\nobreakspace A.3.8\null \nobreakspace\textup{{\textup  {(iii)}}\null }}).
Full faithfulness of $\Sigma$ (\lk{proposition.4.1.4}{Proposition\nobreakspace 4.1.4\null }) lifts $p$ to $q\colon c_n\to Q$ with $\Sigma q\simeq p$, and \lk{proposition.4.1.8}{Proposition\nobreakspace 4.1.8\null } with \lk{proposition.4.1.10}{Proposition\nobreakspace 4.1.10\null } yields $(Q,q)\in\Mol_n$ with $(P,p)\simeq\Sigma(Q,q)$.

\emph{\lk{section*.352}{\textup{{\textup  {(i)}}\null }}$\Leftrightarrow$\lk{section*.354}{\textup{{\textup  {(iii)}}\null }}.}
By \lk{proposition.4.1.9}{Proposition\nobreakspace 4.1.9\null }, \lk{section*.354}{\textup{{\textup  {(iii)}}\null }} holds if and only if $(P,b)\simeq\Sigma Q$ for some $Q\in\Free_n$.
By full faithfulness of $\Sigma$ (\lk{proposition.4.1.4}{Proposition\nobreakspace 4.1.4\null }) and reflection of $\Act$ (\lk{proposition.4.1.8}{Proposition\nobreakspace 4.1.8\null }), this holds if and only if $(P,p)\simeq\Sigma(Q,q)$ for some $(Q,q)\in\Mol_n$.

\emph{The case $n=0$.}
Every $P\in\Mol_1$ has the form $([m],a_m)$ for some $m\geq0$ (\lk{corollary.3.3.21}{Corollary\nobreakspace 3.3.21\null }) with $\Gen_0([m])=\{0,\ldots,m\}$ and endpoints $0,m$.
Thus $\{-,+\}\xrightarrow{\simeq}\Gen_0(P)$ holds if and only if $m=1$, which means $P\simeq c_1\simeq\Sigma c_0$.
\end{proof}

\begin{construction}[Looped two-object molecules]
\label{con:opmol-looped-molecule}
Under $\partial\Mol_2\simeq\Mol_1\times\Mol_1$ (\lk{section*.276}{Theorem\nobreakspace 3.2.3\null \nobreakspace\textup{{\textup  {(ii)}}\null }}, \lk{lemma.3.1.18}{Lemma\nobreakspace 3.1.18\null }), let $(A,a)=\At([0],[1])\in\Mol_2$ (\lk{corollary.3.3.21}{Corollary\nobreakspace 3.3.21\null }, \lk{definition.3.3.1}{Definition\nobreakspace 3.3.1\null }) and form $(P_2,p_2)=\walkingid^*(c_1)\circ_0 A\in\Mol_2$ (\lk{section*.277}{Theorem\nobreakspace 3.2.3\null \nobreakspace\textup{{\textup  {(iii)}}\null }}).
For every $n\geq1$, define the \emph{looped two-object $(n+1)$-molecule} $(P_{n+1},p_{n+1})=(\walkingid^*)^{n-1}(P_2)\in\Mol_{n+1}$ (\lk{section*.278}{Theorem\nobreakspace 3.2.3\null \nobreakspace\textup{{\textup  {(iv)}}\null }}).
\end{construction}

\begin{counterexample}[Endpoint $0$-generators alone do not detect suspensions]
\label{cex:opmol-suspension-image-false}
For every $n\geq1$, the $(n+1)$-molecule $(P_{n+1},p_{n+1})\in\Mol_{n+1}$ of \lk{construction.4.1.15}{Construction\nobreakspace 4.1.15\null } has mark endpoints inducing $\{-,+\}\xrightarrow{\simeq}\Gen_0(P_{n+1})$, yet $P_{n+1}\not\simeq\Sigma Q$ in $\Catn{n+1}$ for every $Q\in\Catn{n}$.
In particular, $(P_{n+1},p_{n+1})$ does not lie in the essential image of $\Sigma\colon\Mol_n\hookrightarrow\Mol_{n+1}$.
\end{counterexample}
\begin{proof}[prf:opmol-suspension-image-false]
By \lk{theorem.3.2.3}{Theorem\nobreakspace 3.2.3\null }\lk{section*.276}{\textup{{\textup  {(ii)}}\null }}--\lk{section*.277}{\textup{{\textup  {(iii)}}\null }} and \lk{lemma.2.1.7}{Lemma\nobreakspace 2.1.7\null }, $A=\At([0],[1])$ has $\Gen_0(A)\simeq\{x\}$, $\Gen_1(A)\simeq\{f\}$ ($f\colon x\to x$), and $\Gen_2(A)\simeq\{e_2\}$.
Hence $P_2=\walkingid^*(c_1)\circ_0 A$ has $\Gen_0(P_2)\simeq\{0,1\}$, $\Gen_1(P_2)\simeq\{\bar f,g\}$, and $\Gen_2(P_2)\simeq\{e_2\}$, where $A\inertto P_2$ sends $x\mapsto0$ and $f$ to a $1$-loop $\bar f$ at~$0$.
By \lk{section*.313}{Lemma\nobreakspace 3.4.1\null \nobreakspace\textup{{\textup  {(iii)}}\null }\nobreakspace\textup{{\textup  {(b)}}\null }}, the endpoints of $p_2$ are $0,1$, inducing $\{-,+\}\xrightarrow{\simeq}\Gen_0(P_2)$.
For every $n\geq1$, \lk{proposition.3.2.5}{Proposition\nobreakspace 3.2.5\null }, \lk{section*.309}{Lemma\nobreakspace 3.4.1\null \nobreakspace\textup{{\textup  {(i)}}\null }}, and \lk{corollary.2.4.1}{Corollary\nobreakspace 2.4.1\null } preserve $\Gen_0(P_{n+1})\simeq\{0,1\}$, the endpoint equivalence, and $(P_{n+1})_{\leq1}\simeq(P_2)_{\leq1}\in\Free_1$.
In $\Map(c_0,\Hom_{P_{n+1}}(0,0))$, the $1$-cells $1_0$ and $\gamma(\bar f)$ satisfy $\deg_1(1_0)=0\neq1=\deg_1(\gamma(\bar f))$ (\lk{section*.184}{Lemma\nobreakspace 2.4.16\null \nobreakspace\textup{{\textup  {(i)}}\null }}, \lk{notation.2.4.17}{Notation\nobreakspace 2.4.17\null }), so $\Hom_{P_{n+1}}(0,0)\not\simeq\{\bullet\}$.
Let $Q\in\Catn{n}$.
By \lk{equation.4.1}{Equation\nobreakspace 4.1\null } at $m_1=0$ (\lk{section*.336}{Lemma\nobreakspace 4.1.2\null \nobreakspace\textup{{\textup  {(i)}}\null }}), $\Map(c_0,\Sigma Q)\simeq\{-,+\}$.
Hence $\Hom_{\Sigma Q}(v,v)\simeq\{\bullet\}$ for every object $v$ of $\Sigma Q$ (\lk{proposition.4.1.4}{Proposition\nobreakspace 4.1.4\null }), so $P_{n+1}\not\simeq\Sigma Q$.
\end{proof}

\begin{remark}[Suspension in the literature]
\label{rem:opmol-suspension-literature}
Loubaton's suspension $[-,1]$ of $(\infty,\omega)$-categories is left adjoint to $\hom_{(-)}(0,1)$ and is stated to have the same four hom categories \cite[{Construction~2.2.1.18 and Proposition~2.2.1.20}]{Lou24}.
With the embeddings $i_n$ of \lk{notation.1.3.12}{Notation\nobreakspace 1.3.12\null }, it extends the suspension of \lk{definition.4.1.3}{Definition\nobreakspace 4.1.3\null }: there is an equivalence $i_{n+1}(\Sigma C)\simeq[i_nC,1]$ under $\partial c_1$, natural in $C\in\Catn{n}$.
Indeed, both sides preserve colimits as functors into bipointed $(\infty,\omega)$-categories and send $a\in\Theta_n$ to the strict suspension $([1];a)$ with its two endpoints (\lk{lemma.4.1.5}{Lemma\nobreakspace 4.1.5\null }, \cite[{\S2.2.1}]{Lou24}), and $\Theta_n$ is dense in $\Catn{n}$ (\lk{proposition.A.3.17}{Proposition\nobreakspace A.3.17\null }).
For strict and flagged higher categories, Campion constructs the suspension adjunction with values in bipointed objects over $[1]$ and proves that suspension preserves pushouts after forgetting this structure \cite[{Theorem~2.25, Corollary~2.26, and Observation~2.27}]{Cam23c}.
\end{remark}

\section{Cell-reversal dualities}\label{sec:opmol-dualities}

\begin{definition}[Cell-reversal dualities]
\label{def:opmol-dualities}
Let $n\geq0$ and $U\subseteq\{1,\ldots,n\}$.
The \emph{cell-reversal duality} $(-)^{\opd{U}}$ is the autoequivalence of $\Catn{n}$ corresponding under \lk{proposition.A.3.20}{Proposition\nobreakspace A.3.20\null } to reversal of the cell directions in $U$ on compact gaunt strict $n$-categories.
Write $\opd{j}=\opd{\{j\}}$ for $1\leq j\leq n$.
On $\Catn{k}$ with $k\leq n$, write $\opd{U}$ for $\opd{U\cap\{1,\ldots,k\}}$.
\end{definition}

\begin{proposition}[Dualities act on free categories and molecules]
\label{prop:opmol-duality-action}
Let $n\geq0$ and $U\subseteq\{1,\ldots,n\}$, with $(-)^{\opd{U}}\colon\Catn{n}\xrightarrow{\simeq}\Catn{n}$ as in \lk{definition.4.2.1}{Definition\nobreakspace 4.2.1\null }.
\begin{enumerate}[label=\textup{(\roman*)}]
  \item\ilb{item:opmol-duality-action-dualities-globes-faces-identities}
  For every $0\leq k\leq n$, the equivalence $(c_k)^{\opd{U}}\simeq c_k$ induced by strict reversal fixes $(\walkingid)^{\opd{U}}\simeq\walkingid$ ($1\leq k\leq n$) and acts on signed faces ($0\leq i<k\leq n$) by
  \[
    (\sigma_i^\pm)^{\opd{U}}\simeq
    \left\{\begin{equations*}[l'l][t]
      \sigma_i^\mp & i+1\in U,\\
      \sigma_i^\pm & i+1\notin U.
    \end{equations*}\right.
  \]
  It identifies $(c_k\amalg_{c_i}c_k)^{\opd{U}}\simeq c_k\amalg_{c_i}c_k$ so that $(\nabla_{i,k})^{\opd{U}}\simeq\nabla_{i,k}$, while $(\mathrm{in}_1,\mathrm{in}_2)^{\opd{U}}$ is equivalent to $(\mathrm{in}_1,\mathrm{in}_2)$ when $i+1\notin U$ and to $(\mathrm{in}_2,\mathrm{in}_1)$ when $i+1\in U$.
  Moreover, $(\partial c_k)^{\opd{U}}\simeq\partial c_k$ compatibly with $\partial c_k\to c_k$.
  \item\ilb{item:opmol-duality-action-dualities-preserve-free-active-inert-structure}
  The autoequivalence $\opd{U}$ preserves $\Act$, $\Inert$, and $\Free_n$, with $\Gen_k(C^{\opd{U}})\simeq\Gen_k(C)$ for every $C\in\Free_n$ and $0\leq k\leq n$.
  \item\ilb{item:opmol-duality-action-dualities-molecules-atomic-operations}
  Consequently, $\opd{U}$ induces equivalences $\Mol(D)\xrightarrow{\simeq}\Mol(D^{\opd{U}})$ ($D\in\Free_n$) and an involutive autoequivalence $(-)^{\opd{U}}\colon\Mol_n\xrightarrow{\simeq}\Mol_n$ preserving atoms and commuting with $\walkingid^*$, such that for every $P\in\Mol_n$ and $0\leq i<n$,
  \[
    \partial_i^\pm(P^{\opd{U}})\simeq
    \left\{\begin{equations*}[l'l][t]
      (\partial_i^\mp P)^{\opd{U}} & i+1\in U,\\
      (\partial_i^\pm P)^{\opd{U}} & i+1\notin U,
    \end{equations*}\right.
  \]
  and for every composable pair $(P,Q)$ in direction $0\leq i<n$,
  \[
    (Q\circ_iP)^{\opd{U}}\simeq
    \left\{\begin{equations*}[l'l][t]
      P^{\opd{U}}\circ_iQ^{\opd{U}} & i+1\in U,\\
      Q^{\opd{U}}\circ_iP^{\opd{U}} & i+1\notin U.
    \end{equations*}\right.
  \]
  \item\ilb{item:opmol-duality-action-commutes-shifted-suspension}
  Putting $U+1=\{j+1:j\in U\}\subseteq\{2,\ldots,n+1\}$, suspension satisfies $(\Sigma C)^{\opd{U+1}}\simeq\Sigma(C^{\opd{U}})$ naturally in $C\in\Catn{n}$ as objects of $(\Catn{n+1})_{\partial c_1/}$.
\end{enumerate}
\end{proposition}
\begin{proof}[prf:opmol-duality-action]
\emph{Assertion~\lk{section*.357}{\textup{{\textup  {(i)}}\null }}.}
The globes and the two-term globular sums are compact gaunt strict $n$-categories (\lk{lemma.1.1.20}{Lemma\nobreakspace 1.1.20\null }), on which $\opd{U}$ is strict reversal (\lk{definition.4.2.1}{Definition\nobreakspace 4.2.1\null }).
Reversal in a direction $j$ exchanges the two $(j-1)$-faces, fixes identity cells, and reverses the order of $(j-1)$-composition.
The globe identifications therefore send a face map $\sigma_i^\pm$ to the opposite face map exactly when $i+1\in U$.
The map $\nabla_{i,k}$ classifies the composite of the two cells of $c_k\amalg_{c_i}c_k$.
Thus reversal of the composition in direction $i+1$ exchanges the inclusions of the two summands under the identification of the reversed composite with $c_k\amalg_{c_i}c_k$, and identifies the composite map with $\nabla_{i,k}$.
Reindexing $\partial c_k=\colim_{(i,\epsilon)\in\Face_k}c_i$ (\lk{notation.1.1.26}{Notation\nobreakspace 1.1.26\null }) along the involution of $\Face_k$ flipping $\epsilon$ for $i+1\in U$ gives $(\partial c_k)^{\opd{U}}\simeq\partial c_k$ compatibly with $\partial c_k\to c_k$.

\emph{Assertion~\lk{section*.358}{\textup{{\textup  {(ii)}}\null }}.}
By~\lk{section*.357}{\textup{{\textup  {(i)}}\null }}, $\opd{U}$ preserves $S_n$ up to equivalence, hence preserves $\Inert=S_n^\perp$ (\lk{definition.1.2.11}{Definition\nobreakspace 1.2.11\null }) and $\Act={}^\perp\Inert$ (\lk{definition.1.2.13}{Definition\nobreakspace 1.2.13\null }).
For $k\leq n$, the functors $\iota_{k,n}\circ\opd{U\cap\{1,\ldots,k\}}$ and $\opd{U}\circ\iota_{k,n}$ agree naturally on $\Theta_k$, because the cells of its objects in dimensions above $k$ are identities (\lk{section*.55}{Proposition\nobreakspace 1.1.24\null \nobreakspace\textup{{\textup  {(ii)}}\null }}).
Both preserve colimits (\lk{section*.54}{Proposition\nobreakspace 1.1.24\null \nobreakspace\textup{{\textup  {(i)}}\null }}), so they agree on $\Catn{k}$ by density of $\Theta_k$ (\lk{proposition.A.3.17}{Proposition\nobreakspace A.3.17\null }).
As an equivalence, $\opd{U}$ commutes with space tensors (\lk{notation.1.1.8}{Notation\nobreakspace 1.1.8\null }) and pushouts, so it sends $B[\pi]$ to $B^{\opd{U}}[\pi^{\opd{U}}]$ with the same generator space.
Induction on $n\geq0$ (\lk{definition.2.1.2}{Definition\nobreakspace 2.1.2\null }) gives preservation of $\Free_n$ and $\Gen_k(C^{\opd{U}})\simeq\Gen_k(C)$.

\emph{Assertion~\lk{section*.359}{\textup{{\textup  {(iii)}}\null }}.}
Because $\opd{U}$ preserves $\Free_n$, $\Act$, $\Inert$ and fixes $c_n$, it induces $\Mol(D)\xrightarrow{\simeq}\Mol(D^{\opd{U}})$ (\lk{definition.3.1.1}{Definition\nobreakspace 3.1.1\null }) and an involution on $\Mol_n$, satisfying $(-)^{\opd{U}}\circ g^!\simeq(g^{\opd{U}})^!\circ(-)^{\opd{U}}$ for every morphism $g$ of $\Free_n$ (\lk{lemma.3.1.3}{Lemma\nobreakspace 3.1.3\null }, \lk{definition.3.1.4}{Definition\nobreakspace 3.1.4\null }).
Substituting~\lk{section*.357}{\textup{{\textup  {(i)}}\null }} at $g=\sigma_i^\pm,\walkingid,\nabla_{i,n}$ together with pushout preservation (\lk{definition.3.3.1}{Definition\nobreakspace 3.3.1\null }, \lk{section*.277}{Theorem\nobreakspace 3.2.3\null \nobreakspace\textup{{\textup  {(iii)}}\null }}) yields all stated formulas.

\emph{Assertion~\lk{section*.360}{\textup{{\textup  {(iv)}}\null }}.}
For $C\in\Theta_n$, both sides are obtained by strict suspension and strict reversal (\lk{definition.4.2.1}{Definition\nobreakspace 4.2.1\null }, \lk{lemma.4.1.5}{Lemma\nobreakspace 4.1.5\null }).
In either of them the endpoints are $-$ and $+$, because $1\notin U+1$, and the hom from $-$ to $+$ is $C^{\opd{U}}$, because direction $j$ of this hom is direction $j+1$ of the suspension.
Thus the two constructions agree naturally on $\Theta_n$.
Both functors preserve colimits in the bipointed category, because suspension is a left adjoint (\lk{definition.4.1.3}{Definition\nobreakspace 4.1.3\null }) and dualities are equivalences fixing the endpoints.
Density of $\Theta_n$ (\lk{proposition.A.3.17}{Proposition\nobreakspace A.3.17\null }) extends this agreement to all $C$ \cite[{Lemma~9.2}]{BSP21}.
\end{proof}

\begin{lemma}[Dualities commute with dimension inclusions]
\label{lem:opmol-duality-dimension}
Let $n\geq0$, let $U\subseteq\{1,\ldots,n\}$, and let $V\subseteq\{1,\ldots,n+1\}$ satisfy $V\cap\{1,\ldots,n\}=U$.
Then the cell-reversal dualities (\lk{definition.4.2.1}{Definition\nobreakspace 4.2.1\null }) satisfy $\iota_{n,n+1}(C^{\opd{U}})\simeq(\iota_{n,n+1}C)^{\opd{V}}$ naturally in $C\in\Catn{n}$.
Moreover, the shifted-suspension equivalences of \lk{section*.360}{Proposition\nobreakspace 4.2.2\null \nobreakspace\textup{{\textup  {(iv)}}\null }} for $U$ and $V$ commute with $\iota_{n,n+1}\colon\Catn{n}\hookrightarrow\Catn{n+1}$ and $\iota_{n+1,n+2}\colon\Catn{n+1}\hookrightarrow\Catn{n+2}$.
\end{lemma}
\begin{proof}[prf:opmol-duality-dimension]
For a compact gaunt strict $n$-category $C$, the inclusion $\iota_{n,n+1}$ adds identity cells in degree $n+1$, on which reversal acts as the identity.
Its reversal in the first $n$ directions is therefore the image of $C^{\opd{U}}$ under the same inclusion.
These strict identities also commute with suspension and reversal of the suspended hom from $-$ to $+$.
The inclusions preserve colimits (\lk{section*.54}{Proposition\nobreakspace 1.1.24\null \nobreakspace\textup{{\textup  {(i)}}\null }}).
The comparisons extend by density and are compatible with the shifted-suspension equivalences since those equivalences were defined by the same restrictions (\lk{proposition.A.3.20}{Proposition\nobreakspace A.3.20\null }).
\end{proof}

\section{Cartesian products and the lax Gray tensor product}\label{sec:opmol-gray}

\begin{proposition}[Cartesian products of globes are not free]
\label{prop:opmol-products-not-molecules}
Let $a,b\geq1$ and $n\geq\max(a,b)$.
Then the cartesian product $c_a\times c_b$ in $\Catn{n}$ does not belong to $\Free_n$.
In particular, $c_a\times c_b$ is not the underlying category of a molecule.
\end{proposition}
\begin{proof}[prf:opmol-products-not-molecules]
The right adjoint $(-)_{\leq1}\colon\Catn{n}\to\Catn{1}$ (\lk{section*.54}{Proposition\nobreakspace 1.1.24\null \nobreakspace\textup{{\textup  {(i)}}\null }}, \cite[{Corollary~7.1.4.28, \href{https://kerodon.net/tag/02KE}{Tag\nobreakspace 02KE}}]{Lur18}) preserves products and carries $\Free_n$ into $\Free_1$ (\lk{corollary.2.6.9}{Corollary\nobreakspace 2.6.9\null }), reducing the claim to $A\times B\notin\Free_1$ for $A=(c_a)_{\leq1}$ and $B=(c_b)_{\leq1}$.
For $j=0,1$, the truncation adjunction identifies $\Map(c_j,A)$ with $\Map(c_j,c_a)$ and $\Map(c_j,B)$ with $\Map(c_j,c_b)$.
By the full embedding of globular sums (\lk{section*.50}{Proposition\nobreakspace 1.1.21\null \nobreakspace\textup{{\textup  {(i)}}\null }}), these spaces are discrete, with the cells and face maps of their strict globes.
Since $a,b\geq1$, the object sets are $\{a_-,a_+\}$ and $\{b_-,b_+\}$, and each nonidentity $1$-cell goes from $-$ to $+$.
The maps from $c_0$ and $c_1$ preserve products, so objects, arrows and endpoints of $A\times B$ are computed componentwise.
Composition is componentwise by functoriality of the projections.
Pick non-identity $1$-cells $e\colon a_-\to a_+$ in $A$ and $e'\colon b_-\to b_+$ in $B$, and form the commutative square in $A\times B$
\[
  \dg{55}{111.71088pt}{26.31938pt}{26.31938pt}
\]
with $u_1=(e,\id_{b_-})$, $v_1=(\id_{a_+},e')$, $u_2=(\id_{a_-},e')$, and $v_2=(e,\id_{b_+})$, so that $v_1\circ_0u_1=(e,e')=v_2\circ_0u_2$.
None of $u_1,v_1,u_2,v_2$ is an identity, and none admits a nontrivial factorization $h\circ_0g$.
For $u_1$, if $u_1=h\circ_0g$, then $h_B\circ_0g_B=\id_{b_-}$ forces $g_B=h_B=\id_{b_-}$, and $h_A\circ_0g_A=e$ forces $g_A=\id_{a_-}$ or $h_A=\id_{a_+}$.
The other three cells are treated in the same way, so all four are primitive (\lk{definition.2.5.2}{Definition\nobreakspace 2.5.2\null }).

If $A\times B\simeq\Free X$ ($X\in\Cpd_1$), they lift to $\tilde u_1,\tilde v_1,\tilde u_2,\tilde v_2\in\Gen_1(X)$ (\lk{proposition.2.5.3}{Proposition\nobreakspace 2.5.3\null }) with $[\tilde u_1]\notin\{[\tilde u_2],[\tilde v_2]\}$ in $\pi_0\Gen_1(X)$ by comparing endpoints.
Applying \lk{section*.184}{Lemma\nobreakspace 2.4.16\null \nobreakspace\textup{{\textup  {(i)}}\null }} with $w=\mathbf1_{\{[\tilde u_1]\}}$ (\lk{definition.2.4.15}{Definition\nobreakspace 2.4.15\null }) to $v_1\circ_0u_1=(e,e')=v_2\circ_0u_2$ gives $1\leq\deg_w(v_1)+\deg_w(u_1)=\deg_w(v_2)+\deg_w(u_2)=0$, a contradiction.
\end{proof}

\subsection{Campion's lax Gray tensor product}
\label{subsec:opmol-campion-gray}

\begin{proposition}[Campion's suspension, Rezk maps and limit descriptions {\cite[{\S\S1.1--1.2}]{Cam23b}}]
\label{src:gbridge-cam23b-rezk-maps}
\nn{}
Use \lk{proposition.A.3.23}{Proposition\nobreakspace A.3.23\null }.
\begin{enumerate}[label=\textup{(\roman*)}]
  \item\ilb{item:gbridge-cam23b-rezk-maps-suspension}
    For $n\leq\omega$, Campion's suspension $\tilde\Sigma\colon\PSh(\Theta_n)\to\PSh(\Theta_{1+n})$ is the composite with the forgetful functor of the unique colimit-preserving extension $\tilde\Sigma_{//}\colon\PSh(\Theta_n)\to\PSh(\Theta_{1+n})_{\partial[1]//[1]}$ of $\theta\mapsto \yo(\Sigma\theta)$, with its two endpoints and its map to $[1]$, into bipointed presheaves over $[1]$ \cite[{Definition~1.6}]{Cam23b}; it is not the left Kan extension of $\theta\mapsto \yo(\Sigma\theta)$ into $\PSh(\Theta_{1+n})$, since $\tilde\Sigma(\varnothing)=\partial[1]$.
    It preserves contractible colimits, in particular pushouts \cite[{Remark~1.8}]{Cam23b}, and the strict nerve $N^{\mathrm{str}}_n\colon\StrCat_n\to\PSh(\Theta_n)$, $C\mapsto\operatorname{Hom}(-,C)$ \cite[{Definition~1.12}]{Cam23b}, carries strict suspensions to suspensions \cite[{Remark~1.13}]{Cam23b}.
  \item\ilb{item:gbridge-cam23b-rezk-maps-finite}
    For $n\leq\omega$, Campion's $\Cat_n=\Cat_n^{\mathrm{inc}<0}$ is the localization of $\Cat_n^{\mathrm{inc}}$ at the Rezk maps $\Sigma^r(\rho\colon I\to[0])$, where $I$ is the walking isomorphism and $\Sigma$ the suspension \cite[{Definition~1.27}]{Cam23b}.
  \item\ilb{item:gbridge-cam23b-rezk-maps-limit}
    $\Cat_\omega^{\mathrm{inc}}\simeq\lim_N\Cat_N^{\mathrm{inc}}$ and $\Cat_\omega\simeq\lim_N\Cat_N$, the limits taken along the forgetful functors, which are restriction along $\Theta_N\hookrightarrow\Theta_{N+1}$; equivalently, $\Cat_\omega^{\mathrm{inc}}$ is the colimit in $\mathrm{Pr}^{\mathrm L}$ of the inclusions $\Cat_N^{\mathrm{inc}}\to\Cat_{N+1}^{\mathrm{inc}}$, left adjoint to these restrictions (\cite[{Remark~1.11}]{Cam23b}; \cite[{Example~1.29}]{Cam23b}; \cite[{Remark~2.9}]{Cam22}).
\end{enumerate}
\end{proposition}

\begin{lemma}[Campion's suspension and Rezk maps in Rezk's terms]
\label{lem:opmol-campion-rezk-comparison}
With the strict nerves $N^{\mathrm{str}}_d$ of \lk{section*.364}{Proposition\nobreakspace 4.3.2\null \nobreakspace\textup{{\textup  {(i)}}\null }}, the following hold.
\begin{enumerate}[label=\textup{(\roman*)}]
  \item\ilb{item:opmol-campion-rezk-comparison-suspension}
    For $d\leq\omega$, Campion's $\tilde\Sigma\colon\PSh(\Theta_d)\to\PSh(\Theta_{1+d})$ (\lk{section*.364}{Proposition\nobreakspace 4.3.2\null \nobreakspace\textup{{\textup  {(i)}}\null }}) is Rezk's $V_d[1]$.
    For every strict $d$-category $C$, there is a natural isomorphism of presheaves
    \[
      N^{\mathrm{str}}_{1+d}(\Sigma C)\cong V_d[1]\bigl(N^{\mathrm{str}}_dC\bigr).
    \]
  \item\ilb{item:opmol-campion-rezk-comparison-completeness}
    For finite $n$, the Rezk maps in $\Cat_n^{\mathrm{inc}}$ (\lk{section*.365}{Proposition\nobreakspace 4.3.2\null \nobreakspace\textup{{\textup  {(ii)}}\null }}) are those with $0\leq r<n$, and in $\PSh(\Theta_n)$ they are Rezk's completeness maps
    \[
      N^{\mathrm{str}}_n(\Sigma^r\rho)\cong V_{n-1}[1]\cdots V_{n-r}[1]\bigl(T_{n-r,\#}p\bigr)
      \qquad(0\leq r<n).
    \]
    Here $p\colon E\to F[0]$ is the map from the discrete nerve of the free-standing isomorphism to the point, and $T_{d,\#}$ is left Kan extension along $\Delta\hookrightarrow\Theta_d$ for $d\geq1$ (\cite[{\S7.6}]{Rez10}; \cite[{\S11.6}]{Rez10}).
  \item\ilb{item:opmol-campion-rezk-comparison-restriction}
    A presheaf $X\in\PSh(\Theta)$ lies in $\Cat_\omega^{\mathrm{inc}}$, respectively $\Cat_\omega$, exactly when for every finite $N$ the restriction $X|_{\Theta_N}$ lies in $\Cat_N^{\mathrm{inc}}$, respectively $\Cat_N$.
\end{enumerate}
\end{lemma}
\begin{proof}[prf:opmol-campion-rezk-comparison]
\nn{}
\emph{Assertion~\lk{section*.367}{\textup{{\textup  {(i)}}\null }}.}
$V_d[1]\colon\PSh(\Theta_d)\to V_d[1](\varnothing)\backslash\PSh(\Theta_{1+d})$ is a left adjoint with $V_d[1](\varnothing)\cong V_d[0]\amalg V_d[0]=\partial[1]$ \cite[{Propositions~4.5 and~4.6}]{Rez10}, and $V_d[1](\yo\theta)\cong \yo(\Sigma\theta)$ \cite[{Lemma~11.10}]{Rez10}, naturally in $\theta$ by the natural isomorphism $F_{\Theta C}\cong V(\Theta F_C)$ of \cite[{\S4.4}]{Rez10}.
Forgetting the map to $[1]$ preserves colimits, so $\tilde\Sigma$ and $V_d[1]$ are colimit-preserving functors into bipointed presheaves which agree on representables, hence agree.

Let $C$ be a strict $d$-category and let $a=[q](c_1,\ldots,c_q)\in\Theta_{1+d}$.
For a nonconstant $\delta\colon[q]\to[1]$, write $i_\delta$ for the index with $\delta(i_\delta-1)<\delta(i_\delta)$.
Rezk's formula for $V$ \cite[{\S4.4}]{Rez10} gives
\[
  V_d[1]\bigl(N^{\mathrm{str}}_dC\bigr)(a)
  \cong\{\const_0,\const_1\}\amalg\coprod_{\delta\colon[q]\twoheadrightarrow[1]}\operatorname{Hom}(c_{i_\delta},C)
  \cong\operatorname{Hom}(a,\Sigma C).
\]
For the second bijection, every $c_j$ is nonempty, $\Hom_{\Sigma C}(+,-)$ is empty, and the endomorphism categories of $\Sigma C$ are terminal, so a strict functor $a\to\Sigma C$ is a monotone map $\delta$ on objects together with a strict functor $c_{i_\delta}\to C$ if $\delta$ is not constant.
A map $a'\to a$ of $\Theta_{1+d}$ over $\alpha\colon[q']\to[q]$ acts on both sides by $\delta\mapsto\delta\alpha$ and by precomposition with its component $c'_{i_{\delta\alpha}}\to c_{i_\delta}$, so the bijection is natural.

\emph{Assertion~\lk{section*.368}{\textup{{\textup  {(ii)}}\null }}.}
The strict $(r+1)$-category $\Sigma^rI$ lies in $\StrCat_n$ exactly when $r<n$.
By~\lk{section*.367}{\textup{{\textup  {(i)}}\null }} for $d=n-r,\ldots,n-1$, the $r$th Rezk map is
\[
  N^{\mathrm{str}}_n(\Sigma^r\rho)\cong V_{n-1}[1]\cdots V_{n-r}[1]\bigl(N^{\mathrm{str}}_{n-r}\rho\bigr).
\]
For $d\geq1$, we have $N^{\mathrm{str}}_dI\cong T_{d,\#}E$.
Indeed, $(T_{d,\#}E)([m](c_1,\ldots,c_m))=E[m]=\operatorname{Hom}([m],I)$ \cite[{Proposition~4.2}]{Rez10}, and a strict functor $[m](c_1,\ldots,c_m)\to I$ into the $1$-category $I$ factors uniquely through $[m]$, because every object $c_i$ of $\Theta$ is connected.
Likewise $N^{\mathrm{str}}_d[0]\cong T_{d,\#}F[0]$ is terminal, so $N^{\mathrm{str}}_d\rho\cong T_{d,\#}p$.
By Rezk's recursion \cite[{\S11.4}]{Rez10}, the maps obtained for $0\leq r<n$ are all of his completeness maps.

\emph{Assertion~\lk{section*.369}{\textup{{\textup  {(iii)}}\null }}.}
For finite $N$, the inclusion $j_{N!}\colon\PSh(\Theta_N)\to\PSh(\Theta)$ is left adjoint to restriction, and it is precomposition with the strict truncation $t_N\colon\Theta\to\Theta_N$ \cite[{Remark~1.5}]{Cam23b}.
It preserves representables and colimits, so every spine inclusion of $\Theta$ is the image of a spine inclusion of $\Theta_N$ for $N$ large.
For $N>r$ and $D\in\{\Sigma^rI,\Sigma^r[0]\}$, we have
\[
  \bigl(j_{N!}N^{\mathrm{str}}_ND\bigr)(b)
  \cong\operatorname{Hom}(t_Nb,D)
  \cong\operatorname{Hom}(b,D)
  \qquad(b\in\Theta)
\]
because $D$ is a strict $N$-category, so $j_{N!}$ also carries the $r$th Rezk map of $\PSh(\Theta_N)$ to that of $\PSh(\Theta)$.
By adjunction, $X$ is local for the image of a map under $j_{N!}$ exactly when $X|_{\Theta_N}$ is local for the map itself, which gives the claim (\lk{section*.3090}{Proposition\nobreakspace A.3.23\null \nobreakspace\textup{{\textup  {(i)}}\null }}, \lk{section*.365}{Proposition\nobreakspace 4.3.2\null \nobreakspace\textup{{\textup  {(ii)}}\null }}).
\end{proof}

\begin{convention}[The univalent globular nerve]
\label{conv:opmol-campion}
Write $\Seg(\Theta)$ for the category of Segal presheaves on the globular site.
Write $\Catn{\omega}$ for its full subcategory on the univalent presheaves and $\Luniv$ for the reflector, the localization at the Rezk maps (\lk{section*.365}{Proposition\nobreakspace 4.3.2\null \nobreakspace\textup{{\textup  {(ii)}}\null }}).
The corresponding finite models are the categories $\Catn{n}$ (\lk{proposition.A.3.17}{Proposition\nobreakspace A.3.17\null }).
\end{convention}

\begin{lemma}[Finite-stage inclusion on the globular site]
\label{lem:gray-campion-theta-inclusion}
For $n\geq0$, let $j_n\colon\Theta_n\hookrightarrow\Theta$ be the inclusion of finite globular sums.
Strict $n$-truncation restricts to a left adjoint $t_n\colon\Theta\to\Theta_n$ to $j_n$.
The presheaf pullback $t_n^*$ is fully faithful and left adjoint to $j_n^*$. On Segal presheaves and on univalent objects the pullback also has a left adjoint.
In the Campion presentation the univalent adjunctions are
\[
 \tau_n^{\mathrm i}\dashv i_n\dashv j_n^*,
 \qquad i_n\colon\Catn{n}\hookrightarrow\Catn{\omega}.
\]
They satisfy $i_b\iota_{a,b}\simeq i_a$ for $a\leq b$ and $j_a^*i_a\simeq\id$.
The left adjoint $\tau_0^{\mathrm i}$ is groupoid completion.
\end{lemma}
\begin{proof}[prf:gray-campion-theta-inclusion]
Strict truncation identifies the two $n$-boundaries of each $(n+1)$-cell, takes the resulting congruence, and regards all higher cells as identities.
A strict functor to a strict $n$-category factors uniquely through this quotient.
Thus strict truncation is a left adjoint, so preserves wedges at the marked endpoints.
The $0$-truncation of a globular sum is a point, since its globes have connected strings of vertices and the wedge glues at endpoints.
For $n>0$, the quotient of a suspension is the suspension of the $(n-1)$-truncation, since the only hom between distinct objects that can carry cells is the suspended hom.
Induction on the wedge-suspension presentation of a globular sum shows that truncation lands in $\Theta_n$.
Both globular sites are full on their strict shapes, so the adjunction restricts to them with $t_n j_n=\id$.

Yoneda and the adjunction identify $t_n^*\yo(a)$ with $\yo(j_na)$ for every $a\in\Theta_n$.
Since presheaf pullbacks preserve colimits, $t_n^*$ is left Kan extension along $j_n^{\op}$.
The unit is the identity by $t_nj_n=\id$.
To see that $t_n^*$ preserves the local objects, use its presheaf left adjoint $t_{n!}$ to test locality.
On representables $t_{n!}\yo(b)=\yo(t_nb)$, and this functor preserves colimits.
Campion's basic wedge and spine maps are wedges of representables and their $s$-fold suspensions
\cite[{Definition~1.7}]{Cam23b}.
For $s<n$, applying $t_{n!}$ computes the same map on the truncated shapes by the wedge and suspension formulas.
If $s\geq n$, all the suspended shapes, their gluing globes, and the target truncate to $c_n$ with identity gluing maps. The resulting map is an equivalence.
The same calculation sends the binary-partition maps of \lk{definition.5.3.1}{Definition\nobreakspace 5.3.1\null } to binary-partition maps or equivalences.

For completeness, the $s$-th Rezk map is the nerve of the $s$-fold suspension of the walking isomorphism to a point \cite[{Definition~1.27}]{Cam23b}.
The strict nerve of the walking isomorphism on $\Theta$ is the pullback of its simplicial nerve along $t_1$, since a strict map from a globular sum to a $1$-category factors through $t_1$.
The simplicial nerve is the colimit of its simplex representables over its category of simplices. Taking the colimit of the associated spaces identifies the classifying space of the index with that of the walking isomorphism, since each simplex is contractible. Thus the index has contractible classifying space.
Thus after $s$ suspensions its nerve is the colimit of the representables of $\Sigma^s[q]$ over the same index: the suspension of presheaves preserves contractible colimits, and on a strict nerve agrees with strict suspension
\cite[{Definition~1.6 and Remarks~1.8 and~1.13}]{Cam23b}.
For $s<n$, all of these shapes and the target $\Sigma^s[0]$ belong to $\Theta_n$, so $t_{n!}$ gives the finite Rezk map.
For $s\geq n$, the diagram is sent to the constant representable of $c_n$ with identity arrows, and the target is the same representable. Its colimit comparison is an equivalence by contractibility of the index.
Restriction $j_n^*$ preserves both local conditions since left Kan extension sends the finite tests to the stable tests.
The restricted pullback preserves limits, computed in presheaves, and is accessible since it is a left adjoint.
The adjoint functor theorem therefore gives its left adjoint \cite[{Theorem~9.5.2.1, \href{https://kerodon.net/tag/06Q5}{Tag\nobreakspace 06Q5}}]{Lur18}.

The finite rigid nerve equivalences of \lk{proposition.A.3.17}{Proposition\nobreakspace A.3.17\null } identify the univalent presheaves with $\Catn{n}$, Campion's Rezk maps being Rezk's completeness maps (\lk{section*.368}{Lemma\nobreakspace 4.3.3\null \nobreakspace\textup{{\textup  {(ii)}}\null }}).
Campion identifies the stable flagged model with the limit of the finite ones \cite[{Remark~1.11}]{Cam23b}.
For the univalent limit, locality for the Rezk maps is tested on the finite stages (\lk{section*.369}{Lemma\nobreakspace 4.3.3\null \nobreakspace\textup{{\textup  {(iii)}}\null }}).
Consequently the fully faithful extensions just proved induce the ambient dimension inclusions. They send each rigid representable to the same strict shape, naturally in strict maps.
For $a\leq b$ let $t_{a,b}$ denote strict truncation restricted to $\Theta_b$.
The recursion for the grid functors of \lk{construction.5.3.2}{Construction\nobreakspace 5.3.2\null } gives $t_{a,b}\delta_b=\delta_a\operatorname{pr}_{1,\ldots,a}$ on objects and maps: truncation keeps the outer ordinal and truncates each wreath entry until the zero stage.
Since the finite rigid nerves restrict to those grid nerves (\lk{proposition.A.3.17}{Proposition\nobreakspace A.3.17\null }), the extension $t_{a,b}^*$ is constant extension along the last coordinates in the grid model.
It therefore agrees with $\iota_{a,b}$ (\lk{section*.54}{Proposition\nobreakspace 1.1.24\null \nobreakspace\textup{{\textup  {(i)}}\null }}).
Truncating from any finite stage or from the stable site gives the same quotient of a shape, which gives the asserted compatibility.
In degree zero the pullback is constant extension of a space, and its left adjoint is the colimit of the underlying presheaf, the groupoid completion.
\end{proof}

\begin{proposition}[Inclusions of $\Catn{n}$ into $\Catn{\omega}$ via $\Theta$-Segal spaces]
\label{prop:opmol-campion-inclusions}
For every $n\geq0$, the inclusion $i_n\colon\Catn{n}\hookrightarrow\Catn{\omega}$ of \lk{lemma.4.3.5}{Lemma\nobreakspace 4.3.5\null } fits into an adjoint triple $\tau_n^{\mathrm i}\dashv i_n\dashv\tau_n$, where $\tau_n=j_n^*$. The inclusion is fully faithful, preserves small limits and small colimits, satisfies $i_n\circ\iota_{k,n}\simeq i_k$ for $0\leq k\leq n$, and matches $\tau_0^{\mathrm i}\circ i_n\simeq\abs{-}\colon\Catn{n}\to\Spa$ (both being left adjoint to $\iota_{0,n}$).
Moreover, $\Catn{\omega}$ is an accessible reflective localization of $\PSh(\Theta)$, and $\Theta_n$ generates $\Catn{n}$ under small colimits.
\end{proposition}
\begin{proof}[prf:opmol-campion-inclusions]
The adjoint triple, the compatibility $i_n\circ\iota_{k,n}\simeq i_k$ and full faithfulness are \lk{lemma.4.3.5}{Lemma\nobreakspace 4.3.5\null }; having adjoints on both sides, $i_n$ preserves small limits and small colimits \cite[{Corollary~7.1.4.28, \href{https://kerodon.net/tag/02KE}{Tag\nobreakspace 02KE}}]{Lur18}.
The right adjoint of $\tau_0^{\mathrm i}\circ i_n$ is $j_n^*\circ i_0\simeq j_n^*\circ i_n\circ\iota_{0,n}\simeq\iota_{0,n}$, so $\tau_0^{\mathrm i}\circ i_n\simeq\abs{-}$ (\lk{notation.1.1.31}{Notation\nobreakspace 1.1.31\null }).
The category $\Catn{\omega}$ is the localization of $\PSh(\Theta)$ at the small sets of spine inclusions and Rezk maps (\lk{section*.3090}{Proposition\nobreakspace A.3.23\null \nobreakspace\textup{{\textup  {(i)}}\null }}, \lk{section*.365}{Proposition\nobreakspace 4.3.2\null \nobreakspace\textup{{\textup  {(ii)}}\null }}, \lk{convention.4.3.4}{Convention\nobreakspace 4.3.4\null }), hence an accessible reflective localization \cite[{Theorem~9.5.7.1, \href{https://kerodon.net/tag/06VH}{Tag\nobreakspace 06VH}}]{Lur18}.
Finally, the smallest full subcategory of $\Catn{n}$ containing $\Theta_n$ and closed under small colimits contains the globes, so it is $\Catn{n}$ by weak generation (\lk{section*.3083}{Proposition\nobreakspace A.3.21\null \nobreakspace\textup{{\textup  {(i)}}\null }}).
\end{proof}

\begin{lemma}[Suspension on the globular site]
\label{lem:opmol-campion-suspension}
Under \lk{proposition.4.3.6}{Proposition\nobreakspace 4.3.6\null }:
\begin{enumerate}[label=\textup{(\roman*)}]
  \item\ilb{item:opmol-campion-suspension-adjoints}
    Campion's bipointed suspension $\tilde\Sigma\colon\PSh(\Theta)\to\PSh(\Theta)_{\partial c_1/}$ (\lk{section*.364}{Proposition\nobreakspace 4.3.2\null \nobreakspace\textup{{\textup  {(i)}}\null }}) localizes to colimit-preserving left adjoints
    \[
      \Sigma_{\Seg}\colon\Seg(\Theta)\longrightarrow\Seg(\Theta)_{\partial c_1/},
      \qquad
      \Sigma\colon\Catn{\omega}\longrightarrow(\Catn{\omega})_{\partial c_1/}
    \]
    left adjoint to $\Hom_{(-)}(-,+)$, satisfying $\Luniv\circ\Sigma_{\Seg}\simeq\Sigma\circ\Luniv$ and sending every $a\in\Theta$ to its strict wreath suspension $([1];a)$.
  \item\ilb{item:opmol-campion-suspension-compatibility}
    For every $n\geq0$, $i_{n+1}\circ\Sigma\simeq\Sigma\circ i_n$ in $\Fun(\Catn{n},(\Catn{\omega})_{\partial c_1/})$ (where the left-hand $\Sigma$ is \lk{definition.4.1.3}{Definition\nobreakspace 4.1.3\null }).
    In particular, the underlying functor $\Sigma\colon\Catn{\omega}\to\Catn{\omega}$ preserves pushouts and satisfies $\Sigma(A\amalg B)\simeq\Sigma A\amalg_{\partial c_1}\Sigma B$.
\end{enumerate}
\end{lemma}
\begin{proof}[prf:opmol-campion-suspension]
\emph{Assertion~\lk{section*.373}{\textup{{\textup  {(i)}}\null }}.}
By \lk{section*.364}{Proposition\nobreakspace 4.3.2\null \nobreakspace\textup{{\textup  {(i)}}\null }}, $\tilde\Sigma\colon\PSh(\Theta)\to\PSh(\Theta)_{\partial c_1/}$ preserves all small colimits and sends $\yo(a)\mapsto \yo(([1];a))$ ($a\in\Theta$), hence admits a right adjoint $\Hom_{(-)}(-,+)\colon\PSh(\Theta)_{\partial c_1/}\to\PSh(\Theta)$ with $\Hom_X(x_-,x_+)(a)\simeq\Map_{\partial c_1/}(\yo(([1];a)),(X,x_-,x_+))$ \cite[{Theorem~9.5.2.1, \href{https://kerodon.net/tag/06Q5}{Tag\nobreakspace 06Q5}}]{Lur18}.
A basic spine inclusion is the $s$-fold suspension of the map from a wedge of representables $\yo(\Sigma\theta_j)$ to the representable of their strict wedge, for some $s\geq0$ \cite[{Definition~1.7}]{Cam23b}.
Hence $\tilde\Sigma$ carries it to the basic spine inclusion with $s$ replaced by $s+1$ (\lk{section*.364}{Proposition\nobreakspace 4.3.2\null \nobreakspace\textup{{\textup  {(i)}}\null }}).
Likewise, for every $r\geq0$, $\tilde\Sigma$ carries the Rezk map $\Sigma^r\rho$ to the Rezk map $\Sigma^{r+1}\rho$ (\lk{section*.365}{Proposition\nobreakspace 4.3.2\null \nobreakspace\textup{{\textup  {(ii)}}\null }}).
Hence $\Hom_{(-)}(-,+)$ carries $\Seg(\Theta)_{\partial c_1/}$ into $\Seg(\Theta)$ and $(\Catn{\omega})_{\partial c_1/}$ into $\Catn{\omega}$.
Restricting right adjoints therefore yields left adjoints $\Sigma_{\Seg}=\Lseg_\Theta\circ\tilde\Sigma|_{\Seg(\Theta)}$ and $\Sigma=\Luniv\circ\Sigma_{\Seg}|_{\Catn{\omega}}$, with $\Luniv\circ\Sigma_{\Seg}\simeq\Sigma\circ\Luniv$ by uniqueness of left adjoints \cite[{Corollary~8.3.4.10, \href{https://kerodon.net/tag/04B7}{Tag\nobreakspace 04B7}}]{Lur18} (both being left adjoint to the inclusion $(\Catn{\omega})_{\partial c_1/}\hookrightarrow\Seg(\Theta)_{\partial c_1/}$ followed by $\Hom_{(-)}(-,+)$).
For $a\in\Theta$, $\yo(([1];a))$ is already univalent in $\Seg(\Theta)$, so $\Sigma_{\Seg}(a)\simeq\Sigma(a)\simeq([1];a)$.

\emph{Assertion~\lk{section*.374}{\textup{{\textup  {(ii)}}\null }}.}
Fix $n\geq0$.
Using $i_{n+1}\dashv\tau_{n+1}$ (\lk{proposition.4.3.6}{Proposition\nobreakspace 4.3.6\null }) and \cite[{Corollary~4.6.8.18, \href{https://kerodon.net/tag/02R3}{Tag\nobreakspace 02R3}}]{Lur18} with $i_{n+1}(\partial c_1)\simeq\partial c_1$, both $F_1=(i_{n+1})_{\partial c_1/}\circ\Sigma$ and $F_2=\Sigma\circ i_n$ are left adjoints $\Catn{n}\to(\Catn{\omega})_{\partial c_1/}$, with right adjoints $R_1(Z,z_-,z_+)=\Hom_{\tau_{n+1}Z}(z_-,z_+)$ and $R_2(Z,z_-,z_+)=\tau_n\Hom_Z(z_-,z_+)$ (\lk{section*.337}{Lemma\nobreakspace 4.1.2\null \nobreakspace\textup{{\textup  {(ii)}}\null }},~\lk{section*.373}{\textup{{\textup  {(i)}}\null }}).
On the full subcategory $\Theta_n\hookrightarrow\Catn{n}$, both $F_1$ and $F_2$ agree with the strict wreath suspension $a\mapsto([1];a)$ (\lk{lemma.4.1.5}{Lemma\nobreakspace 4.1.5\null },~\lk{section*.373}{\textup{{\textup  {(i)}}\null }}).
Since $N_{\Theta_n}\colon\Catn{n}\hookrightarrow\PSh(\Theta_n)$ is fully faithful (\lk{proposition.A.3.17}{Proposition\nobreakspace A.3.17\null }),
\[
  (N_{\Theta_n}R_1)(Z)(a)
  \simeq\Map_{\partial c_1/}(F_1 a,Z)
  \simeq\Map_{\partial c_1/}(F_2 a,Z)
  \simeq(N_{\Theta_n}R_2)(Z)(a)
\]
naturally in $(a,Z)\in\Theta_n^{\op}\times(\Catn{\omega})_{\partial c_1/}$, so $R_1\simeq R_2$ and hence $F_1\simeq F_2$ \cite[{Corollary~8.3.4.10, \href{https://kerodon.net/tag/04B7}{Tag\nobreakspace 04B7}}]{Lur18}.
The pushout and coproduct formulas follow from \cite[{Corollary~7.1.4.28, \href{https://kerodon.net/tag/02KE}{Tag\nobreakspace 02KE}}]{Lur18}, $\Sigma(\varnothing)\simeq\partial c_1$, and \lk{lemma.4.1.6}{Lemma\nobreakspace 4.1.6\null }.
\end{proof}

\begin{proposition}[Strong monoidality of Steiner complexes into $\Seg(\Theta)$]
\label{prop:opmol-steiner-strong-monoidal-flagged}
Let $\mathsf{St}\hookrightarrow\mathsf{ADC}$ be the full subcategory of the complexes with a finite strongly loop-free unital basis (\lk{proposition.A.8.3}{Proposition\nobreakspace A.8.3\null }), with Steiner's tensor product $\otimes^{\mathrm{Ste}}$ and unit $G[0]$ (\lk{proposition.A.8.1}{Proposition\nobreakspace A.8.1\null }).
For the flagged tensor product $\otimes^{\mathrm{Cam}}$ on $\Seg(\Theta)=\Cat_\omega^{\mathrm{inc}}$ (\lk{proposition.4.3.6}{Proposition\nobreakspace 4.3.6\null }, \lk{section*.3093}{Proposition\nobreakspace A.3.23\null \nobreakspace\textup{{\textup  {(iv)}}\null }}), the discrete nerve of $\nu K$ (\lk{section*.3092}{Proposition\nobreakspace A.3.23\null \nobreakspace\textup{{\textup  {(iii)}}\null }}) defines a fully faithful strong monoidal functor
\[
  \nu\colon(\mathsf{St},\otimes^{\mathrm{Ste}},G[0])\hookrightarrow(\Seg(\Theta),\otimes^{\mathrm{Cam}},c_0),
\]
whose image lies in the full subcategory $\Catn{\omega}\hookrightarrow\Seg(\Theta)$ and contains $\Theta$ and $\square$.
If $K\in\mathsf{St}$ and $K_k=0$ for all $k>n$, then $\nu K$ is a gaunt strict $n$-category.
For every $n\geq0$, every gaunt strict $n$-category is $0$-truncated in $\Catn{\omega}$.
\end{proposition}
\begin{proof}[prf:opmol-steiner-strong-monoidal-flagged]
\emph{Step~1: if $K\in\mathsf{St}$ and $K_k=0$ for all $k>n$, then $\nu K$ is a gaunt strict $n$-category.}
By \lk{proposition.4.3.24}{Proposition\nobreakspace 4.3.24\null }, a $k$-cell $x$ of $\nu K$ with $k\geq1$ and $x^\pm_k=0$ satisfies $x^+_{k-1}-x^-_{k-1}=dx^-_k=0$, so it is the identity on its source.
Hence every cell of $\nu K$ of dimension greater than $n$ is an identity.
Let $1\leq k\leq n$, and let $x$ and $y$ be $k$-cells of $\nu K$ whose composite along a common $(k-1)$-cell is an identity.
The composite has entries $x^\pm_k+y^\pm_k$ in degree $k$ \cite[{Definitions~2.6 and~2.8}]{Ste04}, so $x^\pm_k+y^\pm_k=0$.
The submonoid $K^*_k$ is freely generated by a basis of $K_k$ \cite[{Definition~3.1}]{Ste04}, so $x^\pm_k=y^\pm_k=0$, and $x$ and $y$ are identities.
Thus $\nu K$ is gaunt (\lk{definition.1.1.11}{Definition\nobreakspace 1.1.11\null }).

\emph{Step~2: the discrete nerve of a gaunt strict $n$-category $D$ is $i_nD$, and it is $0$-truncated in $\Catn{\omega}$.}
Strict $n$-truncation $t_n\colon\Theta\to\Theta_n$ satisfies $i_nD(\theta)\simeq\Map(t_n\theta,D)$ for every $\theta\in\Theta$ (\lk{lemma.4.3.5}{Lemma\nobreakspace 4.3.5\null }, \lk{notation.5.3.5}{Notation\nobreakspace 5.3.5\null }).
Both $t_n\theta$ and $D$ are gaunt, so this space is the set of strict functors $t_n\theta\to D$ (\lk{theorem.A.3.10}{Theorem\nobreakspace A.3.10\null }), which is the set of strict functors $\theta\to D$.
Hence $i_nD$ is the discrete nerve of $D$.
It is set-valued, hence $0$-truncated in $\PSh(\Theta)$ and in its full subcategory $\Catn{\omega}$.

\emph{Step~3: the embedding into $\Seg(\Theta)$.}
Steiner's equivalence (\lk{proposition.A.8.3}{Proposition\nobreakspace A.8.3\null }) identifies $(\mathsf{St},\otimes^{\mathrm{Ste}},G[0])$ with the monoidally suitable site of finite, unital, strongly loop-free Steiner complexes (\lk{proposition.A.8.1}{Proposition\nobreakspace A.8.1\null }, \lk{section*.3093}{Proposition\nobreakspace A.3.23\null \nobreakspace\textup{{\textup  {(iv)}}\null }}).
By \lk{section*.3093}{Proposition\nobreakspace A.3.23\null \nobreakspace\textup{{\textup  {(iv)}}\null }}, its discrete nerve into $(\Seg(\Theta),\otimes^{\mathrm{Cam}},c_0)$ is fully faithful and strong monoidal, and its image contains $\Theta$ and $\square$ (\lk{proposition.A.8.4}{Proposition\nobreakspace A.8.4\null }).
Because every $K\in\mathsf{St}$ has a finite basis, $K_k=0$ for all sufficiently large $k$, so Steps~1 and~2 show that $\nu K$ lies in the full subcategory $\Catn{\omega}\hookrightarrow\Seg(\Theta)$.
\end{proof}

\begin{lemma}[Odd and even dualities on $\Seg(\Theta)$ are anti-monoidal]
\label{lem:opmol-campion-anti-monoidal-flagged}
Let $\dagger$ be one of the reversals $(-)^{\opd{\mathrm{odd}}}$ and $(-)^{\opd{\mathrm{even}}}$, let $U$ be the set of positive dimensions that it reverses, and let $\ddagger$ be the other reversal.
\begin{enumerate}[label=\textup{(\roman*)}]
  \item\ilb{item:opmol-campion-anti-monoidal-steiner}
    Precomposition with the cell-reversal involution $\dagger\colon\Theta\xrightarrow{\cong}\Theta$ defines an involutive autoequivalence $\dagger$ of $\PSh(\Theta)$.
    It commutes with $\Luniv$ and restricts to involutive autoequivalences of $\Seg(\Theta)$ and $\Catn{\omega}$, and on $\Catn{\omega}\simeq\lim_n\Catn{n}$ it agrees with the dualities of \lk{proposition.4.2.2}{Proposition\nobreakspace 4.2.2\null }.
    Let $j\colon\mathsf{ADC}\to\Seg(\Theta)$ send $K$ to the discrete nerve of $\nu K$ (\lk{notation.4.3.23}{Notation\nobreakspace 4.3.23\null }, \lk{section*.3092}{Proposition\nobreakspace A.3.23\null \nobreakspace\textup{{\textup  {(iii)}}\null }}), and let $K^\dagger$ be the complex with the groups, positive submonoids and augmentation of $K$ in which $d_r$ is negated for every $r\in U$.
    Then, naturally in $K\in\mathsf{ADC}$,
    \[
      j(K^\dagger)\;\simeq\;j(K)^\dagger .
    \]
  \item\ilb{item:opmol-campion-anti-monoidal-flagged-suspension}
    Naturally in $X\in\Seg(\Theta)$,
    \[
      (\Sigma_{\Seg}X)^\dagger\;\simeq\;\Sigma_{\Seg}(X^\ddagger).
    \]
    The equivalence exchanges the two endpoints of $\partial c_1$ for odd reversal and fixes them for even reversal.
  \item\ilb{item:opmol-campion-anti-monoidal-flagged-tensor}
    The reversal $\dagger$ underlies a strong monoidal equivalence
    \[
      \bigl(\Seg(\Theta),\otimes^{\mathrm{Cam}},c_0\bigr)\xrightarrow{\;\simeq\;}\bigl(\Seg(\Theta),(\otimes^{\mathrm{Cam}})^{\rev},c_0\bigr),
    \]
    whose natural comparisons
    \[
      (C\otimes^{\mathrm{Cam}}D)^\dagger\;\simeq\;D^\dagger\otimes^{\mathrm{Cam}}C^\dagger
    \]
    extend the factor swap $x\otimes y\mapsto y\otimes x$ on the cube complexes $G[1]^{\otimes m}$ (\lk{proposition.A.8.4}{Proposition\nobreakspace A.8.4\null }).
\end{enumerate}
\end{lemma}
\begin{proof}[prf:opmol-campion-anti-monoidal-flagged]
\emph{Assertion~\lk{section*.377}{\textup{{\textup  {(i)}}\null }}.}
On the $1$-category $\Theta$, odd and even cell reversals are strict involutive automorphisms preserving spine inclusions (reversing $\circ_0$-wedges under $\opd{\mathrm{odd}}$ and preserving them under $\opd{\mathrm{even}}$) and Rezk maps (since $I^\dagger\cong I$ and $(\Sigma a)^\dagger\cong\Sigma(a^\ddagger)$).
Precomposition on $\PSh(\Theta)$ therefore preserves $\Seg(\Theta)$ and $\Catn{\omega}$ and commutes with $\Luniv$.
For $X\in\Catn{n}$ and $a\in\Theta_n$, the duality of \lk{proposition.4.2.2}{Proposition\nobreakspace 4.2.2\null } restricts to strict reversal on $\Theta_n$ (\lk{section*.357}{Proposition\nobreakspace 4.2.2\null \nobreakspace\textup{{\textup  {(i)}}\null }}), so $\Map(a,X^{\opd{U}})\simeq\Map(a^\dagger,X)$ and the two dualities agree.

Let $K\in\mathsf{ADC}$.
In the double sequence of each cell of $\nu K$ (\lk{proposition.4.3.24}{Proposition\nobreakspace 4.3.24\null }), exchange $x^-_i$ and $x^+_i$ for every $i$ with $i+1\in U$.
The exchanged entries satisfy the relations of $\nu(K^\dagger)$, because the sign of $x^+_i-x^-_i$ changes exactly when $d_{i+1}$ is negated.
The exchange reverses the $i$-dimensional source and target, and the order of $\circ_i$, exactly for $i+1\in U$ \cite[{Definitions~2.6 and~2.8}]{Ste04}.
It is therefore an isomorphism $(\nu K)^\dagger\cong\nu(K^\dagger)$, natural in $K$.
Since $\dagger$ is an involutive automorphism of $\StrCat_\omega$, we have, naturally in $\theta\in\Theta$ and $K$,
\[
  j(K^\dagger)(\theta)
  \cong\Hom_{\StrCat_\omega}\bigl(\theta,(\nu K)^\dagger\bigr)
  \cong\Hom_{\StrCat_\omega}(\theta^\dagger,\nu K)
  =j(K)^\dagger(\theta).
\]

\emph{Assertion~\lk{section*.378}{\textup{{\textup  {(ii)}}\null }}.}
Both sides are colimit-preserving functors $\Seg(\Theta)\to\Seg(\Theta)_{\partial c_1/}$ (\lk{section*.373}{Lemma\nobreakspace 4.3.7\null \nobreakspace\textup{{\textup  {(i)}}\null }}), where in the odd case the bipointing of the left side is composed with the endpoint swap of $\partial c_1$, since $1$-cell reversal swaps endpoints.
On $\Theta$, the isomorphisms $([1];a)^\dagger\cong([1];a^\ddagger)$ of strict wreath suspensions are a natural equivalence between them.
By \cite[{Theorem~8.4.0.3, \href{https://kerodon.net/tag/03W9}{Tag\nobreakspace 03W9}}]{Lur18} and \cite[{Corollary~9.6.3.12, \href{https://kerodon.net/tag/06XT}{Tag\nobreakspace 06XT}}]{Lur18}, this natural equivalence extends to all of $\Seg(\Theta)$.

\emph{Assertion~\lk{section*.379}{\textup{{\textup  {(iii)}}\null }}.}
We first show that the factor swap
\[
  (K\otimes L)^\dagger\longrightarrow L^\dagger\otimes K^\dagger,
  \qquad x\otimes y\longmapsto y\otimes x,
\]
is an isomorphism for all $K,L\in\mathsf{ADC}$ (compare \cite[{Proposition~A.20}]{AM20}).
It is bijective on positive submonoids and preserves the augmentation.
For $r>0$, let $s_r=-1$ if $r\in U$ and $s_r=1$ otherwise, so that $s_r=(-1)^r$ for odd reversal and $s_r=(-1)^{r+1}$ for even reversal.
If $x$ and $y$ have degrees $p$ and $q$ with $p+q>0$, then the swap is compatible with the differentials by the identity
\[
  s_{p+q}\bigl(y\otimes dx+(-1)^p\,dy\otimes x\bigr)
  =s_q\,dy\otimes x+(-1)^q s_p\,y\otimes dx
\]
(\lk{proposition.A.8.1}{Proposition\nobreakspace A.8.1\null }), in which the terms with $dx$ for $p=0$ and with $dy$ for $q=0$ are zero.
The swap is natural and compatible with the associativity and unit constraints, so it makes $\dagger\colon\mathsf{ADC}\to\mathsf{ADC}$ strong monoidal from $\otimes$ to $\otimes^{\rev}$.
There is an isomorphism $G[1]^\dagger\cong G[1]$ that fixes $e$ and exchanges $0$ and $1$ for odd reversal, and fixes the basis for even reversal, since $de=1-0$.
Hence $\dagger$ preserves the cube complexes, and it restricts to a strong monoidal functor on the full subcategory $\square\hookrightarrow\mathsf{St}$ (\lk{proposition.A.8.3}{Proposition\nobreakspace A.8.3\null }, \lk{section*.3091}{Proposition\nobreakspace A.3.23\null \nobreakspace\textup{{\textup  {(ii)}}\null }}).

The canonical functor $b\colon\square\hookrightarrow\Seg(\Theta)$ is strong monoidal for $\otimes^{\mathrm{Cam}}$ (\lk{section*.3111}{Proposition\nobreakspace A.8.8\null \nobreakspace\textup{{\textup  {(ii)}}\null }}, with $L_S=\id$), and $(\Seg(\Theta),(\otimes^{\mathrm{Cam}})^{\rev},c_0)$ is monoidal biclosed and cocomplete (\lk{section*.3093}{Proposition\nobreakspace A.3.23\null \nobreakspace\textup{{\textup  {(iv)}}\null }}).
By~\lk{section*.377}{\textup{{\textup  {(i)}}\null }}, $\dagger\circ b\simeq b\circ\dagger$, so the swap makes $\dagger\circ b\colon\square\to\Seg(\Theta)$ strong monoidal for $(\otimes^{\mathrm{Cam}})^{\rev}$.
Its underlying functor extends cocontinuously along $b$ by the equivalence $\dagger$ of $\Seg(\Theta)$.
Hence it is the restriction along $b$ of a cocontinuous strong monoidal functor $F\colon(\Seg(\Theta),\otimes^{\mathrm{Cam}},c_0)\to(\Seg(\Theta),(\otimes^{\mathrm{Cam}})^{\rev},c_0)$ (\lk{section*.3112}{Proposition\nobreakspace A.8.8\null \nobreakspace\textup{{\textup  {(iii)}}\null }}, with $L_S=\id$).
The colimit-preserving functors $F$ and $\dagger$ agree on the cubes, which are dense in $\Seg(\Theta)$ (\lk{section*.3110}{Proposition\nobreakspace A.8.8\null \nobreakspace\textup{{\textup  {(i)}}\null }}), so $F\simeq\dagger$.
Thus $\dagger$ underlies a strong monoidal equivalence with the asserted comparisons.
\end{proof}

\begin{lemma}[Flagged right-interval five-term formula]
\label{lem:opmol-campion-five-term-flagged}
For every $X\in\Seg(\Theta)$, there is a natural pushout decomposition in $\Seg(\Theta)$,
\[
  \Sigma_{\Seg}X\otimes^{\mathrm{Cam}}c_1
  \;\simeq\;
  \bigl((c_1\vee\Sigma_{\Seg}X)\mathop{\amalg}_{\partial c_1}(\Sigma_{\Seg}X\vee c_1)\bigr)
  \mathop{\amalg}_{\Sigma_{\Seg}(X\otimes^{\mathrm{Cam}}\partial c_1)}
  \Sigma_{\Seg}(X\otimes^{\mathrm{Cam}}c_1),
\]
equivalently the colimit of the diagram
\[
  c_1\vee\Sigma_{\Seg}X
  \longleftarrow\Sigma_{\Seg}(X\otimes^{\mathrm{Cam}}\{0\})
  \longrightarrow\Sigma_{\Seg}(X\otimes^{\mathrm{Cam}}c_1)
  \longleftarrow\Sigma_{\Seg}(X\otimes^{\mathrm{Cam}}\{1\})
  \longrightarrow\Sigma_{\Seg}X\vee c_1,
\]
where
\begin{gather*}
  c_1\vee\Sigma_{\Seg}X=(\{-\}\otimes^{\mathrm{Cam}}c_1)\mathop{\amalg}_{\{-\}\otimes^{\mathrm{Cam}}\{1\}}(\Sigma_{\Seg}X\otimes^{\mathrm{Cam}}\{1\}),
  \\
  \Sigma_{\Seg}X\vee c_1=(\Sigma_{\Seg}X\otimes^{\mathrm{Cam}}\{0\})\mathop{\amalg}_{\{+\}\otimes^{\mathrm{Cam}}\{0\}}(\{+\}\otimes^{\mathrm{Cam}}c_1),
\end{gather*}
with each wedge marked by its two outer endpoints, the left whiskering $w^-_X\colon\Sigma_{\Seg}(X\otimes^{\mathrm{Cam}}\{0\})\to c_1\vee\Sigma_{\Seg}X$ precomposing the vertical hom in $\Sigma_{\Seg}X\otimes^{\mathrm{Cam}}\{1\}$ by the preceding horizontal edge, and the right whiskering $w^+_X\colon\Sigma_{\Seg}(X\otimes^{\mathrm{Cam}}\{1\})\to\Sigma_{\Seg}X\vee c_1$ postcomposing the vertical hom in $\Sigma_{\Seg}X\otimes^{\mathrm{Cam}}\{0\}$ by the following horizontal edge.
\end{lemma}
\begin{proof}[prf:opmol-campion-five-term-flagged]
By \cite[{Lemma~3.6}]{Cam23b}, for every $Y\in\Seg(\Theta)$ there is a natural pushout decomposition in $\Seg(\Theta)$,
\[
  c_1\otimes^{\mathrm{Cam}}\Sigma_{\Seg}Y
  \;\simeq\;
  \bigl((\Sigma_{\Seg}Y\vee c_1)\mathop{\amalg}_{\partial c_1}(c_1\vee\Sigma_{\Seg}Y)\bigr)
  \mathop{\amalg}_{\Sigma_{\Seg}(\partial c_1\otimes^{\mathrm{Cam}}Y)}
  \Sigma_{\Seg}(c_1\otimes^{\mathrm{Cam}}Y),
\]
where $\Sigma_{\Seg}Y\vee c_1=(\{0\}\otimes^{\mathrm{Cam}}\Sigma_{\Seg}Y)\amalg_{\{0\}\otimes\{+\}}(c_1\otimes^{\mathrm{Cam}}\{+\})$ receives $\Sigma_{\Seg}(\{0\}\otimes^{\mathrm{Cam}}Y)$ and $c_1\vee\Sigma_{\Seg}Y=(c_1\otimes^{\mathrm{Cam}}\{-\})\amalg_{\{1\}\otimes\{-\}}(\{1\}\otimes^{\mathrm{Cam}}\Sigma_{\Seg}Y)$ receives $\Sigma_{\Seg}(\{1\}\otimes^{\mathrm{Cam}}Y)$ (in Steiner's orientation $\partial(e\otimes f)=(1\otimes f+e\otimes -)-(0\otimes f+e\otimes +)$).

Set $Y:=X^{\opd{\mathrm{even}}}$ and apply the colimit-preserving autoequivalence $(-)^{\opd{\mathrm{odd}}}$ of \lk{lemma.4.3.9}{Lemma\nobreakspace 4.3.9\null }.
Since $c_1^{\opd{\mathrm{odd}}}\cong c_1$ swaps $0\leftrightarrow 1$, whereas $c_1^{\opd{\mathrm{even}}}=c_1$ fixes $0$ and $1$, \lk{section*.378}{Lemma\nobreakspace 4.3.9\null \nobreakspace\textup{{\textup  {(ii)}}\null }} and \lk{section*.379}{Lemma\nobreakspace 4.3.9\null \nobreakspace\textup{{\textup  {(iii)}}\null }} give natural equivalences
\begin{equations*}[rL]
  \bigl(c_1\otimes^{\mathrm{Cam}}\Sigma_{\Seg}Y\bigr)^{\opd{\mathrm{odd}}}
  &\;\simeq\;(\Sigma_{\Seg}Y)^{\opd{\mathrm{odd}}}\otimes^{\mathrm{Cam}}c_1^{\opd{\mathrm{odd}}}
  \;\simeq\;\Sigma_{\Seg}X\otimes^{\mathrm{Cam}}c_1,\\
  \bigl(\Sigma_{\Seg}(c_1\otimes^{\mathrm{Cam}}Y)\bigr)^{\opd{\mathrm{odd}}}
  &\;\simeq\;\Sigma_{\Seg}\bigl((c_1\otimes^{\mathrm{Cam}}Y)^{\opd{\mathrm{even}}}\bigr)
  \;\simeq\;\Sigma_{\Seg}\bigl(Y^{\opd{\mathrm{even}}}\otimes^{\mathrm{Cam}}c_1^{\opd{\mathrm{even}}}\bigr)
  \;\simeq\;\Sigma_{\Seg}(X\otimes^{\mathrm{Cam}}c_1),
\end{equations*}
reversing the two wedges (as $1$-cell reversal reverses $\circ_0$-composition and swaps $-\leftrightarrow +$ and $0\leftrightarrow 1$ on the outside):
\[
  (\Sigma_{\Seg}Y\vee c_1)^{\opd{\mathrm{odd}}}\;\simeq\;c_1\vee\Sigma_{\Seg}X,
  \qquad
  (c_1\vee\Sigma_{\Seg}Y)^{\opd{\mathrm{odd}}}\;\simeq\;\Sigma_{\Seg}X\vee c_1.
\]
This sends $\{0\}\otimes^{\mathrm{Cam}}\Sigma_{\Seg}Y\mapsto\Sigma_{\Seg}X\otimes^{\mathrm{Cam}}\{1\}$ and $\{1\}\otimes^{\mathrm{Cam}}\Sigma_{\Seg}Y\mapsto\Sigma_{\Seg}X\otimes^{\mathrm{Cam}}\{0\}$.
Inside $\Sigma_{\Seg}$, the even dual fixes $\{0\}$ and $\{1\}$, sending $\Sigma_{\Seg}(\{0\}\otimes^{\mathrm{Cam}}Y)\mapsto\Sigma_{\Seg}(X\otimes^{\mathrm{Cam}}\{0\})$ into $c_1\vee\Sigma_{\Seg}X$ and $\Sigma_{\Seg}(\{1\}\otimes^{\mathrm{Cam}}Y)\mapsto\Sigma_{\Seg}(X\otimes^{\mathrm{Cam}}\{1\})$ into $\Sigma_{\Seg}X\vee c_1$.
This gives the stated natural pushout in $\Seg(\Theta)$.
\end{proof}

\begin{proposition}[Orientation of the suspension-cylinder pushouts]
\label{prop:gorient-suspension-cylinders}
For every strict $\omega$-category $C$ there are isomorphisms, natural in $C$,
\[
  \Sigma(C^{\circ})\;\cong\;\bigl(c_1\otimes C\bigr)\amalg_{\partial c_1\otimes C}\partial c_1,
  \qquad
  \Sigma C\;\cong\;\bigl(C\otimes c_1\bigr)\amalg_{C\otimes\partial c_1}\partial c_1 .
\]
In general $\Sigma C\not\cong(c_1\otimes C)\amalg_{\partial c_1\otimes C}\partial c_1$: for the strict $1$-category $V=\{0\to1,\ 0\to2\}$ the left-cylinder quotient is $\Sigma(V^{\circ})$, whose hom category $V^{\circ}=V^{\mathrm{op}}$ has a terminal object while $V$ has none.
\end{proposition}
\begin{proof}[prf:gorient-suspension-cylinders]
The pushout $(c_1\otimes C)\amalg_{\partial c_1\otimes C}\partial c_1$ collapses each end $\{\varepsilon\}\otimes C$ to a point, so it is $c_0\amalg_C(c_1\otimes C)\amalg_C c_0$, and the first isomorphism is \lk{proposition.A.8.6}{Proposition\nobreakspace A.8.6\null }.
For the second, write $X^{\mathrm{odd}}$ and $X^{\mathrm{ev}}$ for the odd and even duals, so that $X^{\circ}=(X^{\mathrm{odd}})^{\mathrm{ev}}$ \cite[{\S1.8}]{AM20}.
Both are automorphisms of the category of strict $\omega$-categories, so they preserve pushouts, and $(A\otimes B)^{\mathrm{odd}}\cong B^{\mathrm{odd}}\otimes A^{\mathrm{odd}}$ naturally \cite[{Proposition~A.22}]{AM20}.
The odd dual of $\Sigma X$ reverses its $1$-cells, which exchanges the objects $0$ and $1$, and its $(i+1)$-cells for $i$ even and positive; after renaming the objects, $(\Sigma X)^{\mathrm{odd}}\cong\Sigma(X^{\mathrm{ev}})$.
Moreover $c_1^{\mathrm{odd}}\cong c_1$ by the isomorphism exchanging the endpoints, which preserves $\partial c_1$.
Applying $(-)^{\mathrm{odd}}$ to the first isomorphism for $C'=C^{\mathrm{odd}}$ therefore gives
\[
  \Sigma\bigl((C'^{\circ})^{\mathrm{ev}}\bigr)\;\cong\;\bigl(C'^{\mathrm{odd}}\otimes c_1\bigr)\amalg_{C'^{\mathrm{odd}}\otimes\partial c_1}\partial c_1 .
\]
The odd dual exchanges the two endpoints on both sides.
After relabelling them, the isomorphism respects the ordered endpoints.
Since $(C'^{\circ})^{\mathrm{ev}}=C'^{\mathrm{odd}}=C$, this is the second isomorphism, natural in $C$.
On augmented directed complexes the two forms are visible in the boundary formulas $\partial(x\otimes e)=\partial x\otimes e+(-1)^{\deg x}x\otimes(1-0)$ and $\partial(e\otimes x)=(1-0)\otimes x-e\otimes\partial x$: modulo the ends, the first keeps the boundary of $x$ and the second reverses it.
For $V$, the hom category $\Hom(0,1)$ of the left quotient is $V^{\circ}$ by the first isomorphism; $V^{\circ}$ has the terminal object $0$ and $V$ has no terminal object, so the two suspensions are not isomorphic.
\end{proof}

\begin{lemma}[The flagged right cylinder quotient is a suspension]
\label{lem:opmol-campion-suspension-cylinder-flagged}
For every $B\in\Seg(\Theta)$, there is a natural pushout square in $\Seg(\Theta)$,
\[
  \dg{56}{160.49692pt}{29.12395pt}{29.12395pt}
\]
with left vertical arrow induced by $B\to c_0$.
\end{lemma}
\begin{proof}[prf:opmol-campion-suspension-cylinder-flagged]
Write $\cC=\Seg(\Theta)$, $\otimes=\otimes^{\mathrm{Cam}}$, $\Sigma=\Sigma_{\Seg}$, $I=c_1$, and $E=\partial c_1$.
Let $p_B\colon B\otimes E\to E$ be induced by $B\to c_0$, and define $L,R\colon\cC\to\cC_{E/}$ by
\[
  L(B):=\Bigl(E\longrightarrow(B\otimes I)\mathop{\amalg}_{B\otimes E}E\Bigr),
  \qquad
  R(B):=\Sigma B.
\]

\emph{Step~1: $L$ and $R$ preserve small colimits.}
By \lk{section*.373}{Lemma\nobreakspace 4.3.7\null \nobreakspace\textup{{\textup  {(i)}}\null }}, $R$ is a left adjoint.
Writing $[I,-]_R$ for the right internal hom of the monoidal biclosed category $(\cC,\otimes,c_0)$ (\lk{section*.3093}{Proposition\nobreakspace A.3.23\null \nobreakspace\textup{{\textup  {(iv)}}\null }}), for every $z=(z_-,z_+)\colon E\to Z$ in $\cC_{E/}$ we have natural equivalences
\begin{equations*}[rL]
  \Map_{\cC_{E/}}\bigl(L(B),z\bigr)
  &\;\simeq\;\fib_{z\circ p_B}\Bigl(\Map_\cC(B\otimes I,Z)\longrightarrow\Map_\cC(B\otimes E,Z)\Bigr)\\
  &\;\simeq\;\Map_\cC\Bigl(B,\;[I,Z]_R\mathop{\times}_{Z\times Z}\{(z_-,z_+)\}\Bigr),
\end{equations*}
so $L$ is likewise a left adjoint.
Hence both $L$ and $R$ preserve all small colimits \cite[{Corollary~7.1.4.28, \href{https://kerodon.net/tag/02KE}{Tag\nobreakspace 02KE}}]{Lur18}.

\emph{Step~2: the strict quotient maps extend to a natural transformation $\psi\colon L\Rightarrow R$.}
For every $a\in\Theta$, let $q_a\colon a\otimes I\to\Sigma a$ be the strict right-cylinder quotient map of \lk{proposition.4.3.11}{Proposition\nobreakspace 4.3.11\null }.
It is a map of $\cC$ with target $\Sigma_{\Seg}a\simeq([1];a)$ by \lk{proposition.4.3.8}{Proposition\nobreakspace 4.3.8\null } and \lk{section*.373}{Lemma\nobreakspace 4.3.7\null \nobreakspace\textup{{\textup  {(i)}}\null }}.
Its restriction to $a\otimes E$ is $p_a$ followed by the two endpoints $E\to\Sigma a$, so it induces a map $\psi_a\colon L(a)\to R(a)$ under $E$, natural in $a\in\Theta$.
Because $\cC$ is an accessible reflective localization of $\PSh(\Theta)$, restriction along $\Theta\hookrightarrow\cC$ is fully faithful on colimit-preserving functors (\cite[{Theorem~8.4.0.3, \href{https://kerodon.net/tag/03W9}{Tag\nobreakspace 03W9}}]{Lur18}, \cite[{Corollary~9.6.3.12, \href{https://kerodon.net/tag/06XT}{Tag\nobreakspace 06XT}}]{Lur18}).
By Step~1, $\psi|_\Theta$ therefore extends uniquely to a natural transformation $\psi\colon L\Rightarrow R$ on all of $\cC$.

\emph{Step~3: if $\psi_G$ is an equivalence for $G=c_n$, then $L(\Sigma G)\simeq\Sigma^2G$ in $\cC$.}
Put $W:=(I\vee\Sigma G)\amalg_E(\Sigma G\vee I)$.
By \lk{lemma.4.3.10}{Lemma\nobreakspace 4.3.10\null }, $\Sigma G\otimes I\simeq\Sigma(G\otimes I)\amalg_{\Sigma(G\otimes E)}W$, and the map $\Sigma G\otimes E\to\Sigma G\otimes I$ factors through the two copies of $\Sigma G$ in $W$.
Collapsing these copies gives
\begin{equations*}[rL]
  W\mathop{\amalg}_{\Sigma G\otimes E}E
  &\;\simeq\;\bigl((I\vee\Sigma G)\mathop{\amalg}_{\Sigma G}c_0\bigr)
  \mathop{\amalg}_{E}
  \bigl((\Sigma G\vee I)\mathop{\amalg}_{\Sigma G}c_0\bigr)\\
  &\;\simeq\;I\mathop{\amalg}_{E}I
  \;\simeq\;\Sigma E,
\end{equations*}
where the first wedge becomes the suspension of $\{0\}$ and the second the suspension of $\{1\}$.
The whiskering $w^-_G\colon\Sigma(G\otimes\{0\})\to I\vee\Sigma G$ followed by the collapse of $\Sigma G$ is an endpoint-preserving map $\Sigma G\to I$, and so is $w^+_G\colon\Sigma(G\otimes\{1\})\to\Sigma G\vee I$ followed by the corresponding collapse.
The only such map is $\Sigma(G\to c_0)$, so the composite $\Sigma(G\otimes E)\to W\to\Sigma E$ is $\Sigma(p_G)$.
Since $\Sigma\colon\cC\to\cC$ preserves pushouts (\lk{section*.373}{Lemma\nobreakspace 4.3.7\null \nobreakspace\textup{{\textup  {(i)}}\null }}, \lk{lemma.4.1.6}{Lemma\nobreakspace 4.1.6\null }), pushout pasting \cite[{Proposition~7.6.2.40, \href{https://kerodon.net/tag/03FZ}{Tag\nobreakspace 03FZ}}]{Lur18} gives
\[
  L(\Sigma G)\;\simeq\;\Sigma(G\otimes I)\mathop{\amalg}_{\Sigma(G\otimes E)}\Sigma E
  \;\simeq\;\Sigma\bigl(L(G)\bigr)\;\simeq\;\Sigma^2G .
\]

\emph{Step~4: $\psi$ is an equivalence.}
Every $\theta\in\Theta$ is a finite spine colimit of globes, so the globes generate $\cC$ under small colimits.
By Step~1 it suffices to prove that $\psi_{c_n}$ is an equivalence for every $n\geq0$, by induction on $n$.
For $n=0$, the quotient map $q_{c_0}$ is the identity of $I$, so $\psi_{c_0}\colon I\amalg_EE\to I$ is an equivalence.
Suppose that $\psi_G$ is an equivalence for $G=c_n$.
Under the equivalence of Step~3, $\psi_{\Sigma G}$ becomes an endomorphism $h$ of $\Sigma^2G=c_{n+2}$ in $\Theta$.
If $h\neq\id$, then $h$ classifies an identity cell of $c_{n+2}$, so $h$ factors through one of the two faces $f\colon c_{n+1}\to c_{n+2}$.
Then the strict functor $q_{\Sigma G}$, which is the restriction of $\psi_{\Sigma G}$ along $\Sigma G\otimes I\to L(\Sigma G)$, factors through $f$ (\lk{proposition.4.3.8}{Proposition\nobreakspace 4.3.8\null }).
The face $f$ is injective on cells and contains both endpoints of $\Sigma^2G$.
Since $\Sigma^2G$ is the strict pushout of $\Sigma G\otimes I$ and $E$ over $\Sigma G\otimes E$ (\lk{proposition.4.3.11}{Proposition\nobreakspace 4.3.11\null }), the identity of $c_{n+2}$ factors through $f$, which is impossible.
Hence $h=\id$, and $\psi_{\Sigma G}$ is an equivalence.
\end{proof}

Using strong monoidality of the univalent reflector $\Luniv\colon\Seg(\Theta)\to\Catn{\omega}$ (\lk{proposition.A.8.7}{Proposition\nobreakspace A.8.7\null }, established in \lk{lemma.25.6.28}{Lemma\nobreakspace 25.6.28\null } from the flagged results above), the preceding four results descend to $\Catn{\omega}$.

\begin{proposition}[Strong monoidality of Steiner complexes into $\Catn{\omega}$]
\label{prop:opmol-steiner-strong-monoidal}
Let $\mathsf{St}\hookrightarrow\mathsf{ADC}$ be the full subcategory of the complexes with a finite strongly loop-free unital basis (\lk{proposition.A.8.3}{Proposition\nobreakspace A.8.3\null }), with Steiner's tensor product $\otimes^{\mathrm{Ste}}$ and unit $G[0]$ (\lk{proposition.A.8.1}{Proposition\nobreakspace A.8.1\null }).
For the tensor product of \lk{proposition.A.8.7}{Proposition\nobreakspace A.8.7\null }, the discrete nerve of $\nu K$ (\lk{proposition.4.3.8}{Proposition\nobreakspace 4.3.8\null }) defines a fully faithful strong monoidal functor
\[
  \nu\colon(\mathsf{St},\otimes^{\mathrm{Ste}},G[0])\hookrightarrow(\Catn{\omega},\otimes^{\mathrm{Cam}},c_0).
\]
If $K\in\mathsf{St}$ and $K_k=0$ for all $k>n$, then $\nu K$ is a gaunt strict $n$-category, and every gaunt strict $n$-category is $0$-truncated in $\Catn{\omega}$.
In particular, every object of $\Theta$ and every cube in $\square$ lies in the essential image of $\nu$, and every finite iterated Gray product $a_1\otimes^{\mathrm{Cam}}\cdots\otimes^{\mathrm{Cam}}a_r$ of globular sums and cubes in $\Catn{\omega}$ lies in the essential image of $\nu$.
Such a product is therefore $0$-truncated in $\Catn{\omega}$, and gaunt in $\Catn{n}$ whenever it lies in $\Catn{n}$.
Moreover, $c_i\otimes^{\mathrm{Cam}}[m]\simeq\nu(G[i]\otimes\lambda[m])$ in $\Catn{\omega}$ for all $i,m\geq0$.
\end{proposition}
\begin{proof}[prf:opmol-steiner-strong-monoidal]
By \lk{proposition.4.3.8}{Proposition\nobreakspace 4.3.8\null }, $\nu\colon(\mathsf{St},\otimes^{\mathrm{Ste}},G[0])\hookrightarrow(\Seg(\Theta),\otimes^{\mathrm{Cam}},c_0)$ is fully faithful and strong monoidal, takes gaunt $0$-truncated values in the full subcategory $\Catn{\omega}\hookrightarrow\Seg(\Theta)$, and satisfies the dimension bound.
On $\Catn{\omega}$, the reflector $\Luniv$ is the identity.
Since $\Luniv$ is strong monoidal (\lk{proposition.A.8.7}{Proposition\nobreakspace A.8.7\null }), $\nu\simeq\Luniv\circ\nu$ is fully faithful and strong monoidal into $(\Catn{\omega},\otimes^{\mathrm{Cam}},c_0)$.
The cubes $\square^n=\nu(G[1]^{\otimes n})$ and the objects of $\Theta$ lie in the essential image of $\nu$ (\lk{proposition.4.3.8}{Proposition\nobreakspace 4.3.8\null }, \lk{proposition.A.8.4}{Proposition\nobreakspace A.8.4\null }), and $\mathsf{St}$ is closed under $\otimes^{\mathrm{Ste}}$ (\lk{proposition.A.8.1}{Proposition\nobreakspace A.8.1\null }).
Hence every finite iterated Gray product of globular sums and cubes in $\Catn{\omega}$ lies in the essential image of $\nu$, so it is $0$-truncated in $\Catn{\omega}$.
If such a product lies in $\Catn{n}$, then it is $0$-truncated there, because $i_n$ is fully faithful (\lk{proposition.4.3.6}{Proposition\nobreakspace 4.3.6\null }), and hence gaunt (\lk{theorem.A.3.10}{Theorem\nobreakspace A.3.10\null }).
Finally, $c_i\cong\nu G[i]$ and $[m]\cong\nu\lambda[m]$ (\lk{proposition.4.3.25}{Proposition\nobreakspace 4.3.25\null }, \lk{lemma.4.3.27}{Lemma\nobreakspace 4.3.27\null }, \lk{proposition.A.8.3}{Proposition\nobreakspace A.8.3\null }), so strong monoidality gives $c_i\otimes^{\mathrm{Cam}}[m]\simeq\nu(G[i]\otimes\lambda[m])$.
\end{proof}

\begin{lemma}[Odd and even dualities on $\Catn{\omega}$ are anti-monoidal]
\label{lem:opmol-campion-anti-monoidal}
Let $\dagger$ be one of the reversals $(-)^{\opd{\mathrm{odd}}}$ and $(-)^{\opd{\mathrm{even}}}$ on $\Catn{\omega}$ (\lk{section*.377}{Lemma\nobreakspace 4.3.9\null \nobreakspace\textup{{\textup  {(i)}}\null }}), and let $\ddagger$ be the other reversal.
\begin{enumerate}[label=\textup{(\roman*)}]
  \item\ilb{item:opmol-campion-anti-monoidal-suspension}
    Naturally in $X\in\Catn{\omega}$,
    \[
      (\Sigma X)^\dagger\;\simeq\;\Sigma(X^\ddagger).
    \]
    The equivalence exchanges the two endpoints of $\partial c_1$ for odd reversal and fixes them for even reversal.
  \item\ilb{item:opmol-campion-anti-monoidal-tensor}
    The reversal $\dagger$ underlies a strong monoidal equivalence
    \[
      \bigl(\Catn{\omega},\otimes^{\mathrm{Cam}},c_0\bigr)\xrightarrow{\;\simeq\;}\bigl(\Catn{\omega},(\otimes^{\mathrm{Cam}})^{\rev},c_0\bigr),
    \]
    whose natural comparisons
    \[
      (C\otimes^{\mathrm{Cam}}D)^\dagger\;\simeq\;D^\dagger\otimes^{\mathrm{Cam}}C^\dagger
    \]
    extend the factor swap $x\otimes y\mapsto y\otimes x$ on the cube complexes $G[1]^{\otimes m}$ (\lk{proposition.A.8.4}{Proposition\nobreakspace A.8.4\null }).
\end{enumerate}
\end{lemma}
\begin{proof}[prf:opmol-campion-anti-monoidal]
\emph{Assertion~\lk{section*.385}{\textup{{\textup  {(i)}}\null }}.}
Because $\dagger$ and $\ddagger$ commute with $\Luniv$ (\lk{section*.377}{Lemma\nobreakspace 4.3.9\null \nobreakspace\textup{{\textup  {(i)}}\null }}) and $\Luniv\circ\Sigma_{\Seg}\simeq\Sigma\circ\Luniv$ (\lk{section*.373}{Lemma\nobreakspace 4.3.7\null \nobreakspace\textup{{\textup  {(i)}}\null }}), applying $\Luniv$ to \lk{section*.378}{Lemma\nobreakspace 4.3.9\null \nobreakspace\textup{{\textup  {(ii)}}\null }} yields the claimed equivalence on $\Catn{\omega}$.

\emph{Assertion~\lk{section*.386}{\textup{{\textup  {(ii)}}\null }}.}
By \lk{section*.3022}{Lemma\nobreakspace 25.6.28\null \nobreakspace\textup{{\textup  {(i)}}\null }} and \lk{proposition.A.8.7}{Proposition\nobreakspace A.8.7\null }, $\Catn{\omega}=\Luniv\Seg(\Theta)$ is an exponential ideal for $\otimes^{\mathrm{Cam}}$ with strong monoidal reflector $\Luniv$, and $(\Catn{\omega},(\otimes^{\mathrm{Cam}})^{\rev},c_0)$ is monoidal biclosed and cocomplete (\lk{proposition.4.3.6}{Proposition\nobreakspace 4.3.6\null }).
Let $b\colon\square\hookrightarrow\Seg(\Theta)$ be the canonical cube functor, and set $b_{\Catn{\omega}}:=\Luniv\circ b\colon\square\to\Catn{\omega}$, which is strong monoidal (\lk{section*.3111}{Proposition\nobreakspace A.8.8\null \nobreakspace\textup{{\textup  {(ii)}}\null }}).
By \lk{section*.377}{Lemma\nobreakspace 4.3.9\null \nobreakspace\textup{{\textup  {(i)}}\null }} and \lk{section*.379}{Lemma\nobreakspace 4.3.9\null \nobreakspace\textup{{\textup  {(iii)}}\null }}, $\dagger\circ b_{\Catn{\omega}}\simeq\Luniv\circ\dagger\circ b$ is strong monoidal from $(\square,\otimes)$ into $(\Catn{\omega},(\otimes^{\mathrm{Cam}})^{\rev},c_0)$, extending the factor swap on the cube complexes.
Its underlying functor extends cocontinuously along $b_{\Catn{\omega}}$ by the autoequivalence $\dagger$ of $\Catn{\omega}$.
Hence it is the restriction along $b_{\Catn{\omega}}$ of a cocontinuous strong monoidal functor $F\colon(\Catn{\omega},\otimes^{\mathrm{Cam}},c_0)\to(\Catn{\omega},(\otimes^{\mathrm{Cam}})^{\rev},c_0)$ (\lk{section*.3112}{Proposition\nobreakspace A.8.8\null \nobreakspace\textup{{\textup  {(iii)}}\null }}).
Because $b_{\Catn{\omega}}(\square)$ is dense in $\Catn{\omega}$ (\lk{section*.3110}{Proposition\nobreakspace A.8.8\null \nobreakspace\textup{{\textup  {(i)}}\null }}), $F\simeq\dagger$, so $\dagger$ underlies a strong monoidal equivalence with the asserted comparisons.
\end{proof}

\begin{lemma}[Right-interval five-term formula and naturality of whiskerings]
\label{lem:opmol-campion-five-term}
For every $X\in\Catn{\omega}$, there is a natural pushout decomposition
\[
  \Sigma X\otimes^{\mathrm{Cam}}c_1
  \;\simeq\;
  \bigl((c_1\vee\Sigma X)\mathop{\amalg}_{\partial c_1}(\Sigma X\vee c_1)\bigr)
  \mathop{\amalg}_{\Sigma(X\otimes^{\mathrm{Cam}}\partial c_1)}
  \Sigma(X\otimes^{\mathrm{Cam}}c_1),
\]
equivalently the colimit of the diagram
\begin{equation}\label{eq:opmol-five-term}
  c_1\vee\Sigma X
  \longleftarrow\Sigma(X\otimes^{\mathrm{Cam}}\{0\})
  \longrightarrow\Sigma(X\otimes^{\mathrm{Cam}}c_1)
  \longleftarrow\Sigma(X\otimes^{\mathrm{Cam}}\{1\})
  \longrightarrow\Sigma X\vee c_1,
\end{equation}
where
\begin{gather*}
  c_1\vee\Sigma X=(\{-\}\otimes^{\mathrm{Cam}}c_1)\mathop{\amalg}_{\{-\}\otimes^{\mathrm{Cam}}\{1\}}(\Sigma X\otimes^{\mathrm{Cam}}\{1\}),
  \\
  \Sigma X\vee c_1=(\Sigma X\otimes^{\mathrm{Cam}}\{0\})\mathop{\amalg}_{\{+\}\otimes^{\mathrm{Cam}}\{0\}}(\{+\}\otimes^{\mathrm{Cam}}c_1),
\end{gather*}
with the left whiskering $w^-_X\colon\Sigma(X\otimes^{\mathrm{Cam}}\{0\})\to c_1\vee\Sigma X$ precomposing the vertical hom in $\Sigma X\otimes^{\mathrm{Cam}}\{1\}$ by the preceding horizontal edge, and the right whiskering $w^+_X\colon\Sigma(X\otimes^{\mathrm{Cam}}\{1\})\to\Sigma X\vee c_1$ postcomposing the vertical hom in $\Sigma X\otimes^{\mathrm{Cam}}\{0\}$ by the following horizontal edge.
Mark each wedge by its two outer endpoints.
Moreover, the whiskerings $w^-_X\colon\Sigma X\to c_1\vee\Sigma X$ and $w^+_X\colon\Sigma X\to\Sigma X\vee c_1$ are the unique natural transformations out of $\Sigma\colon\Catn{\omega}\to(\Catn{\omega})_{\partial c_1/}$ restricting on $\Theta$ to these composites in strict globular sums (giving \lk{notation.4.3.35}{Notation\nobreakspace 4.3.35\null } naturally on $\Catn{m}$ upon restricting along $i_m$).
\end{lemma}
\begin{proof}[prf:opmol-campion-five-term]
Applying the colimit-preserving strong monoidal reflector $\Luniv\colon\Seg(\Theta)\to\Catn{\omega}$ (\lk{proposition.A.8.7}{Proposition\nobreakspace A.8.7\null }, \lk{section*.373}{Lemma\nobreakspace 4.3.7\null \nobreakspace\textup{{\textup  {(i)}}\null }}) to \lk{lemma.4.3.10}{Lemma\nobreakspace 4.3.10\null } yields the stated natural pushout decomposition in $\Catn{\omega}$.

Let $u\colon\Theta\hookrightarrow\Catn{\omega}$ be the inclusion.
Every $X\in\Catn{\omega}$ is the colimit of the globular sums $u(a)\to X$ (\cite[{Theorem~8.4.2.1, \href{https://kerodon.net/tag/03W2}{Tag\nobreakspace 03W2}}]{Lur18}, \cite[{Definition~8.4.1.15, \href{https://kerodon.net/tag/03VP}{Tag\nobreakspace 03VP}}]{Lur18}), because $\Catn{\omega}$ is a reflective localization of $\PSh(\Theta)$ that contains $\Theta$ (\lk{proposition.4.3.6}{Proposition\nobreakspace 4.3.6\null }).
The functor $\Sigma\colon\Catn{\omega}\to(\Catn{\omega})_{\partial c_1/}$ preserves these colimits (\lk{section*.373}{Lemma\nobreakspace 4.3.7\null \nobreakspace\textup{{\textup  {(i)}}\null }}), so it is the left Kan extension of $\Sigma u$ along $u$.
Hence $\Map(\Sigma,H)\simeq\Map(\Sigma u,Hu)$ for every functor $H\colon\Catn{\omega}\to(\Catn{\omega})_{\partial c_1/}$, and natural transformations out of $\Sigma$ are determined by their restriction to $\Theta$.
There $c_1\vee\Sigma a$ and $\Sigma a\vee c_1$ are gaunt globular sums.
With the outer endpoints marked, the two strict maps are given on the hom of $\Sigma a$ by composition with the specified horizontal edge.
They agree with the globe formulas of \lk{notation.4.3.35}{Notation\nobreakspace 4.3.35\null }, and strict functoriality of composition makes these maps natural on $\Theta$.
Restricting along $i_m\colon\Catn{m}\hookrightarrow\Catn{\omega}$ (\lk{proposition.4.3.6}{Proposition\nobreakspace 4.3.6\null }) makes $w^\pm$ natural on $\Catn{m}$.
\end{proof}

\begin{lemma}[The right cylinder quotient is a suspension]
\label{lem:opmol-campion-suspension-cylinder}
For every $B\in\Catn{\omega}$, there is a natural pushout square
\begin{equation}\label{eq:opmol-suspension-cylinder}
  \dg{57}{160.49692pt}{28.2755pt}{28.2755pt}
\end{equation}
with left vertical arrow induced by $B\to c_0$.
\end{lemma}
\begin{proof}[prf:opmol-campion-suspension-cylinder]
Applying the colimit-preserving strong monoidal reflector $\Luniv\colon\Seg(\Theta)\to\Catn{\omega}$ (\lk{proposition.A.8.7}{Proposition\nobreakspace A.8.7\null }, \lk{section*.373}{Lemma\nobreakspace 4.3.7\null \nobreakspace\textup{{\textup  {(i)}}\null }}) to \lk{lemma.4.3.12}{Lemma\nobreakspace 4.3.12\null } yields the natural pushout square~\lk{equation.4.3}{Equation\nobreakspace 4.3\null } in $\Catn{\omega}$.
\end{proof}

\subsection{Globe attachments and finite closure}
\label{subsec:opmol-campion-finite-closure}

\begin{notation}[Campion cylinder notation]
\label{not:gray-campion-globe-boundaries}
Use Campion's product on $\Catn{\omega}$ (\lk{proposition.A.8.7}{Proposition\nobreakspace A.8.7\null }), denoted $\otimes$ in this section, and its suspension (\lk{lemma.4.3.7}{Lemma\nobreakspace 4.3.7\null }). Write $I=c_1$, $E=\partial c_1$, and $d_r=\mathrm{bd}_r\colon\partial c_r\to c_r$ (\lk{notation.1.1.26}{Notation\nobreakspace 1.1.26\null }). All pushout-products below use $\otimes$ in \lk{definition.4.3.38}{Definition\nobreakspace 4.3.38\null }.
For every $a,b\geq0$, write $\partial(c_a\otimes c_b)$ for the domain of $d_a\mathbin\square d_b$.
\end{notation}

\begin{lemma}[Two pushout squares for Campion cylinders]
\label{lem:opmol-campion-cylinder-attachments}
Use \lk{notation.4.3.17}{Notation\nobreakspace 4.3.17\null }. For every arrow $u\colon X_0\to X_1$ in $\Catn{\omega}$, set $D(u):=\mathrm{dom}(u\mathbin\square d_1)$. There are pushout squares, natural in $u$,
\[
  \dg{58}{162.75037pt}{29.03859pt}{31.05965pt}
  \qquad
  \dg{59}{113.53192pt}{28.15642pt}{31.27248pt}
\]
Here $\kappa_X$ is the inclusion of the suspended cylinder in the five-term decomposition of \lk{lemma.4.3.15}{Lemma\nobreakspace 4.3.15\null }, and $q_X$ is the quotient collapsing the two ends of the right interval cylinder in \lk{lemma.4.3.16}{Lemma\nobreakspace 4.3.16\null }. The two horizontal maps in the second square are cobase changes of $X_1\otimes E\to E$ induced by $X_1\to c_0$.
\end{lemma}
\begin{proof}[prf:opmol-campion-cylinder-attachments]
For a natural pushout square $F_0(X)\to F_1(X)$ over $G_0(X)\to G_1(X)$, form the two sources
\[
  D_F=F_1(X_0)\amalg_{F_0(X_0)}F_0(X_1),
  \qquad
  D_G=G_1(X_0)\amalg_{G_0(X_0)}G_0(X_1).
\]
The square from $F_0(X_1)\to D_F$ to $G_0(X_1)\to D_G$ is the cobase change of the natural square at $X_0$, by the defining pushouts and pasting. The outside rectangle from $F_0(X_1)\to F_1(X_1)$ to $G_0(X_1)\to G_1(X_1)$ is the natural square at $X_1$. Hence the square from $D_F\to F_1(X_1)$ to $D_G\to G_1(X_1)$ is a pushout. Also $D_F\to D_G$ and $F_1(X_1)\to G_1(X_1)$ are both cobase changes of $F_0(X_1)\to G_0(X_1)$.

For the five-term square take
\[
  (F_0(X),F_1(X),G_0(X),G_1(X))=
  \bigl(\Sigma(X\otimes E),\Sigma(X\otimes I),W(X),\Sigma X\otimes I\bigr),
\]
where $W(X)=(I\vee\Sigma X)\amalg_E(\Sigma X\vee I)$. The two marked wedges in \lk{lemma.4.3.15}{Lemma\nobreakspace 4.3.15\null } glue along their outer endpoints. Their colimit consists of the four outside edges glued along their four common vertices, so it is naturally
\[
  W(X)\simeq(\Sigma X\otimes E)\amalg_{E\otimes E}(E\otimes I).
\]
The map from $F_0(X)$ into $W(X)$ is the pair of long-hom whiskerings of \lk{lemma.4.3.15}{Lemma\nobreakspace 4.3.15\null }; the map from $W(X)$ is the outside-edge cocone. These are the specified maps of the natural pushout, and $\kappa_X$ is its other cocone leg.
Pushout pasting in the outside-edge presentation gives
\[
  W(X_1)\simeq W(X_0)\amalg_{\Sigma X_0\otimes E}(\Sigma X_1\otimes E).
\]
Consequently $D_G=(\Sigma X_0\otimes I)\amalg_{\Sigma X_0\otimes E}(\Sigma X_1\otimes E)=D(\Sigma u)$, with the indicated map into $\Sigma X_1\otimes I$. Suspension preserves pushouts by \lk{section*.374}{Lemma\nobreakspace 4.3.7\null \nobreakspace\textup{{\textup  {(ii)}}\null }}, so $D_F\simeq\Sigma D(u)$ with its map $\Sigma(u\mathbin\square d_1)$. The comparison is the first square.

For the quotient square take $(F_0(X),F_1(X),G_0(X),G_1(X))=(X\otimes E,X\otimes I,E,\Sigma X)$, with $G_0$ constant. Now $D_F=D(u)$ and $D_G\simeq\Sigma X_0$, with the induced map $\Sigma u$. The naturality of \lk{lemma.4.3.16}{Lemma\nobreakspace 4.3.16\null } identifies the lower horizontal arrow with $q_{X_1}$ and the common cobase-change map with the collapse $X_1\otimes E\to E$.
\end{proof}

\begin{lemma}[Campion globe products attach one cell]
\label{lem:opmol-campion-globe-leibniz}
Under \lk{notation.4.3.17}{Notation\nobreakspace 4.3.17\null }, for every $a,b\geq0$, $d_a\mathbin\square d_b$ is a cobase change of $d_{a+b}$ in $\Catn{\omega}$. For $b\geq2$, the square comparing $d_{b-1}\mathbin\square d_1$ to $d_b$ induced by the right-cylinder quotient has horizontal arrows given by cobase change of
\[
  c_{b-1}\amalg c_{b-1}\xrightarrow{\ \walkingid^{b-1}\amalg\walkingid^{b-1}\ }c_0\amalg c_0 .
\]
\end{lemma}
\begin{proof}[prf:opmol-campion-globe-leibniz]
Under $\Sigma d_r\simeq d_{r+1}$ (\lk{section*.374}{Lemma\nobreakspace 4.3.7\null \nobreakspace\textup{{\textup  {(ii)}}\null }}, \lk{lemma.4.1.5}{Lemma\nobreakspace 4.1.5\null }), the second square of \lk{lemma.4.3.18}{Lemma\nobreakspace 4.3.18\null } at $u=d_{b-1}$ is the stated cylinder quotient. Here $c_{b-1}\otimes E$ is the coproduct of two copies of $c_{b-1}$ by the unit law and separate colimit preservation, so its map into $E$ is the stated coproduct of collapses.

As $d_0=(\varnothing\to c_0)$, the unit rule of \lk{section*.411}{Lemma\nobreakspace 4.3.39\null \nobreakspace\textup{{\textup  {(i)}}\null }} gives $d_a\mathbin\square d_0\simeq d_a$ and $d_0\mathbin\square d_b\simeq d_b$ for every $a,b$. Use the corresponding identity attaching squares in these cases.
For $a\geq1$, suppose $d_{a-1}\mathbin\square d_1$ is a cobase change of $d_a$. Suspending this pushout makes $\Sigma(d_{a-1}\mathbin\square d_1)$ a cobase change of $d_{a+1}$, by \lk{section*.374}{Lemma\nobreakspace 4.3.7\null \nobreakspace\textup{{\textup  {(ii)}}\null }}. The first square of \lk{lemma.4.3.18}{Lemma\nobreakspace 4.3.18\null } at $u=d_{a-1}$ then makes $d_a\mathbin\square d_1$ a cobase change of the suspended arrow. This gives the right-interval case for all $a$.

For $b\geq2$, suppose $d_a\mathbin\square d_{b-1}$ is a cobase change of $d_{a+b-1}$ for every $a$. Starting from $d_{a+b}$, use the three successive cobase changes
\[
  d_{a+b}
    \longrightarrow d_{a+b-1}\mathbin\square d_1
    \longrightarrow (d_a\mathbin\square d_{b-1})\mathbin\square d_1
    \simeq d_a\mathbin\square(d_{b-1}\mathbin\square d_1)
    \longrightarrow d_a\mathbin\square d_b .
\]
The first is the right-interval case. The second is the inductive attaching square after taking pushout-product with $d_1$. The third is the cylinder quotient after taking pushout-product with $d_a$ on the left. The middle equivalence and both pushout-product operations are justified by \lk{section*.412}{Lemma\nobreakspace 4.3.39\null \nobreakspace\textup{{\textup  {(ii)}}\null }} and \lk{section*.413}{Lemma\nobreakspace 4.3.39\null \nobreakspace\textup{{\textup  {(iii)}}\null }}. Pasting gives the required square with source arrow $d_{a+b}$ and target arrow $d_a\mathbin\square d_b$. Its bottom map is the Campion attaching cell.
\end{proof}

\begin{lemma}[Dimension of the Campion product]
\label{lem:opmol-campion-gray-dimension}
For every $a,b\geq0$, the product in \lk{proposition.A.8.7}{Proposition\nobreakspace A.8.7\null } restricts along the inclusions of \lk{proposition.4.3.6}{Proposition\nobreakspace 4.3.6\null } to
\[
  \otimes^{\mathrm{Cam}}\colon\Catn{a}\times\Catn{b}\longrightarrow\Catn{a+b},
\]
preserving small colimits separately in each variable.
\end{lemma}
\begin{proof}[prf:opmol-campion-gray-dimension]
We prove $c_r\otimes c_s\in\Catn{r+s}$ by induction on $r+s$. If $r=0$ or $s=0$, use the tensor unit. Otherwise, every globe in either boundary diagram in \lk{notation.1.1.26}{Notation\nobreakspace 1.1.26\null } has smaller degree than the corresponding globe. The source of $d_r\mathbin\square d_s$ is therefore a colimit of tensor products of globes of total degree at most $r+s-1$, since the tensor preserves colimits separately. By induction and colimit preservation of the inclusions (\lk{proposition.4.3.6}{Proposition\nobreakspace 4.3.6\null }), this source belongs to $\Catn{r+s-1}$. By \lk{lemma.4.3.19}{Lemma\nobreakspace 4.3.19\null }, adjoining $c_{r+s}$ along its boundary yields $c_r\otimes c_s$ in $\Catn{r+s}$.

For fixed $r\leq a$, the full subcategory of $\Catn{b}$ of objects $Y$ with $c_r\otimes Y\in\Catn{a+b}$ contains the globes through degree $b$ and is closed under small colimits. It equals $\Catn{b}$ by \lk{section*.3083}{Proposition\nobreakspace A.3.21\null \nobreakspace\textup{{\textup  {(i)}}\null }}. For each such $Y$, apply the same argument in $\Catn{a}$ to the objects $X$ with $X\otimes Y\in\Catn{a+b}$. Full faithfulness and colimit preservation of the inclusions give the asserted restriction and its colimit preservation.
\end{proof}

\begin{lemma}[Activity of the right globe attachments]
\label{lem:gray-campion-right-globe-active}
With the notation of \lk{notation.4.3.17}{Notation\nobreakspace 4.3.17\null }, in the right-interval attaching square of \lk{lemma.4.3.19}{Lemma\nobreakspace 4.3.19\null } at $d_a\mathbin\square d_1$, the map from $\partial c_{a+1}$ and the map from $c_{a+1}$ are active. In particular, $c_a\otimes I$, with this active top cell, is an $(a+1)$-atom.
\end{lemma}
\begin{proof}[prf:gray-campion-right-globe-active]
Work in $\Catn{a+1}$, with the boundary of the tensor computed in $\Catn{a}$ by \lk{lemma.4.3.20}{Lemma\nobreakspace 4.3.20\null } and the colimit-preserving inclusions. Activity of the boundary maps is preserved under the inclusion by \lk{section*.97}{Lemma\nobreakspace 1.2.18\null \nobreakspace\textup{{\textup  {(i)}}\null }}. At $a=0$ both maps are identities by the unit law. For $a>0$, the construction of the attaching square first suspends the previous square and then takes the first comparison of \lk{lemma.4.3.18}{Lemma\nobreakspace 4.3.18\null } at $d_{a-1}$. Suspension preserves activity by \lk{proposition.4.1.8}{Proposition\nobreakspace 4.1.8\null }. In that comparison both horizontal maps are cobase changes of the map
\[
 \Sigma(c_{a-1}\otimes E)
 \longrightarrow
 (I\vee c_a)\amalg_E(c_a\vee I)
\]
as in its natural-pushout proof. Its components on the two copies of $c_a$ are the two outer-endpoint whiskerings of \lk{lemma.4.3.15}{Lemma\nobreakspace 4.3.15\null }. For the first, composition with the preceding interval edge is the active globular codiagonal to $c_a\amalg_{c_0}c_a$ followed by collapse of the first globe to $c_1$ by the iterated unit. For the second, composition with the following edge uses the corresponding collapse on the second globe. These formulas hold on the strict globular sums by the description of $\nabla_{0,a}$ in \lk{notation.1.1.10}{Notation\nobreakspace 1.1.10\null } and agree there with the two strict maps of the five-term formula. The codiagonal, the iterated units and their cobase changes are active by \lk{proposition.1.2.15}{Proposition\nobreakspace 1.2.15\null } and \lk{section*.90}{Corollary\nobreakspace 1.2.16\null \nobreakspace\textup{{\textup  {(i)}}\null }}. Their union over $E$ is a colimit of active arrows. The comparison and both horizontal maps of the attaching square are therefore active by cobase change and composition.

By the free and inert assertions of \lk{theorem.4.3.33}{Theorem\nobreakspace 4.3.33\null } applied to the squares of \lk{lemma.4.3.19}{Lemma\nobreakspace 4.3.19\null }, the right-interval Leibniz boundary is a pushout of free categories of dimension at most $a$ along inert legs, hence is free in that degree (\lk{theorem.2.6.2}{Theorem\nobreakspace 2.6.2\null }, \lk{lemma.2.1.7}{Lemma\nobreakspace 2.1.7\null }). The active attaching sphere makes the resulting square the atom attachment of \lk{definition.3.3.1}{Definition\nobreakspace 3.3.1\null }.
\end{proof}

\begin{lemma}[Activity of Campion cylinder whiskerings]
\label{lem:opmol-campion-whiskerings-active}
Use \lk{notation.4.3.17}{Notation\nobreakspace 4.3.17\null }, the outer whiskerings $w_X^-$ and $w_X^+$ of \lk{lemma.4.3.15}{Lemma\nobreakspace 4.3.15\null }, and the middle leg $\kappa_X$ of \lk{lemma.4.3.18}{Lemma\nobreakspace 4.3.18\null }. If a finite-dimensional $X$ admits an active map from a globe, then $w^-_X,w^+_X$ and $\kappa_X$ are active. In particular, this applies to $X=c_j$ and $X=c_j\otimes I$ for all $j\geq0$.
\end{lemma}
\begin{proof}[prf:opmol-campion-whiskerings-active]
On $c_j$, the left whiskering is the walking $0$-composition $\nabla_{0,j+1}$ followed by $\walkingid^j\vee\id_{c_{j+1}}$, and the right whiskering has the collapse in the second summand. These are the long-hom whiskerings of \lk{lemma.4.3.15}{Lemma\nobreakspace 4.3.15\null }, so they are active by \lk{section*.91}{Corollary\nobreakspace 1.2.16\null \nobreakspace\textup{{\textup  {(ii)}}\null }} and closure under cobase change and composition (\lk{section*.90}{Corollary\nobreakspace 1.2.16\null \nobreakspace\textup{{\textup  {(i)}}\null }}, \lk{section*.84}{Proposition\nobreakspace 1.2.15\null \nobreakspace\textup{{\textup  {(ii)}}\null }}).
If $c_j\actto X$ is active, its suspension is active by \lk{proposition.4.1.8}{Proposition\nobreakspace 4.1.8\null } and \lk{section*.374}{Lemma\nobreakspace 4.3.7\null \nobreakspace\textup{{\textup  {(ii)}}\null }}. Naturality of each whiskering makes its composite with this suspension a composite of a globe whiskering and a cobase change of the suspension. Left cancellation (\lk{section*.86}{Proposition\nobreakspace 1.2.15\null \nobreakspace\textup{{\textup  {(iv)}}\null }}) proves that the whiskering of $X$ is active. The whiskerings, glued along the identity of $E$, are the map $\Sigma(X\otimes E)\to W(X)$ of \lk{section*.390}{Proof of\space Lemma\nobreakspace 4.3.18\null }. Taking a colimit and then a cobase change in the five-term square gives activity of $\kappa_X$.

For $X=c_j$ use its identity mark. For $X=c_j\otimes I$ use the active globe map of \lk{lemma.4.3.21}{Lemma\nobreakspace 4.3.21\null } in dimension $j+1$ (\lk{lemma.4.3.20}{Lemma\nobreakspace 4.3.20\null }).
\end{proof}

\begin{notation}[Augmented directed complexes]
\label{not:opmol-steiner}
Following \cite[{Definitions~2.2, 2.4, and~2.8, and Theorem~2.11}]{Ste04}, write $\mathsf{ADC}$ for the category of augmented directed complexes, with chain differential $d\colon K_k\to K_{k-1}$, augmentation $\epsilon\colon K_0\to\Z$, and submonoids $K^*_k\subseteq K_k$ ($k\geq0$).
Write $\lambda\colon\StrCat_\omega\rightleftarrows\mathsf{ADC}:\nu$ for Steiner's linearization and nerve functors.
\end{notation}

\begin{proposition}[Cells of the Steiner nerve {\cite[{Definitions~2.6 and~2.8 and Proposition~2.7}]{Ste04}}]
\label{src:opmol-steiner-nerve-cells}
In the notation of \lk{notation.4.3.23}{Notation\nobreakspace 4.3.23\null }, for every augmented directed complex $K\in\mathsf{ADC}$ and every $r\geq0$, an $r$-cell $x\in(\nu K)_r$ is a double sequence
\[
  x=(x^-_0,x^+_0,\ldots,x^-_r,x^+_r,0,0,\ldots)
\]
with $x^\delta_k\in K^*_k$ for all $0\leq k\leq r$ and $\delta\in\{-,+\}$, $\epsilon x^-_0=\epsilon x^+_0=1$, $x^-_r=x^+_r$, and $x^+_k-x^-_k=dx^-_{k+1}=dx^+_{k+1}$ for $0\leq k<r$.
For $r\geq1$ and $\delta\in\{-,+\}$, its $(r-1)$-dimensional source and target are
\[
  d^\delta_{r-1}x=(x^-_0,x^+_0,\ldots,x^-_{r-2},x^+_{r-2},x^\delta_{r-1},x^\delta_{r-1},0,0,\ldots).
\]
\end{proposition}

\begin{proposition}[Globe and ordered-sequence complexes {\cite[{Examples~3.9 and~4.7}]{Ste04}}]
\label{src:opmol-steiner-globes-simplices}
Use \lk{notation.4.3.23}{Notation\nobreakspace 4.3.23\null }.
\begin{enumerate}[label=\textup{(\roman*)}]
  \item\ilb{item:opmol-steiner-globes-simplices-globe}
  For every $i\geq0$, the $i$-globe $c_i$ satisfies $\lambda(c_i)\cong G[i]$, where $G[i]$ is the complex of~\lk{section*.396}{\textup{{\textup  {(ii)}}\null }} for the dimension sequence $0,1,\ldots,i-1,i,i-1,\ldots,1,0$ \cite[{Examples~3.9 and~4.7}]{Ste04}.
  Its strongly loop-free unital basis consists of elements $g^-_p,g^+_p$ in each degree $0\leq p<i$ and a single element $g_i$ in degree~$i$, with $G[i]_p=0$ for every $p>i$.
  For $i=0$, this basis is $\{g_0\}$ with $\epsilon g_0=1$.
  For $i\geq1$, this basis has the total order
  \[
    g^-_0 < g^-_1 < \cdots < g^-_{i-1} < g_i < g^+_{i-1} < \cdots < g^+_1 < g^+_0,
  \]
  with augmentation $\epsilon g^\pm_0=1$ and differentials
  \[
    dg^\pm_p=g^+_{p-1}-g^-_{p-1}\quad(1\leq p<i),
    \qquad
    dg_i=g^+_{i-1}-g^-_{i-1}.
  \]
  \item\ilb{item:opmol-steiner-globes-simplices-sequence}
  Let $B$ be a finite nonempty totally ordered set with dimensions $\abs{b}\geq0$, whose first and last elements have dimension~$0$ and whose adjacent elements have dimensions differing by~$1$.
  For $\abs{b}>0$, let $\delta^-b$ be the last element of dimension $\abs{b}-1$ before $b$ and $\delta^+b$ the first one after $b$.
  Then $db=\delta^+b-\delta^-b$ ($\abs{b}>0$) and $\epsilon b=1$ ($\abs{b}=0$) define an augmented directed complex with strongly loop-free unital basis $B$ \cite[{Example~3.9}]{Ste04}.
\end{enumerate}
\end{proposition}

\begin{proposition}[Atom bijections are isomorphisms {\cite[{Theorem~5.7}]{Ste04}}]
\label{src:opmol-steiner-atom-isomorphism}
Use \lk{notation.4.3.23}{Notation\nobreakspace 4.3.23\null }.
Let $C$ be a strict $\omega$-category composition-generated by a set $E$, let $K\in\mathsf{ADC}$ have a loop-free unital basis, and let $\theta\colon C\to\nu K$ be a strict functor restricting to a dimension-preserving bijection from $E$ to the atoms of $\nu K$.
Then $\theta$ is an isomorphism.
\end{proposition}

\begin{lemma}[Steiner complexes of simplices]
\label{lem:opmol-steiner-simplices}
For every $m\geq0$, the augmented directed complex $\lambda[m]$ has strongly loop-free unital basis $\{v_0,v_1,\ldots,v_m\}$ in degree~$0$, basis $\{e_1,\ldots,e_m\}$ in degree~$1$ (empty when $m=0$) with $de_r=v_r-v_{r-1}$ for $1\leq r\leq m$, and $(\lambda[m])_p=0$ for $p\geq2$.
\end{lemma}
\begin{proof}[prf:opmol-steiner-simplices]
Let $L_m$ be the complex of \lk{section*.396}{Proposition\nobreakspace 4.3.25\null \nobreakspace\textup{{\textup  {(ii)}}\null }} for the ordered set $v_0<e_1<v_1<\cdots<e_m<v_m$ with $\abs{v_r}=0$ and $\abs{e_r}=1$; it has the stated basis and differential.
The objects $0,\ldots,m$ and the edges $r-1\to r$ ($1\leq r\leq m$) composition-generate $[m]$, which is the free category on these edges.
Since $d^-_0\langle e_r\rangle=\langle v_{r-1}\rangle$ and $d^+_0\langle e_r\rangle=\langle v_r\rangle$, sending $r$ to the atom $\langle v_r\rangle$ and $r-1\to r$ to the atom $\langle e_r\rangle$ therefore defines a strict functor $[m]\to\nu L_m$ restricting to a dimension-preserving bijection onto the atoms of $\nu L_m$, which is an isomorphism (\lk{proposition.4.3.26}{Proposition\nobreakspace 4.3.26\null }).
Since $\lambda\dashv\nu$ restricts to an equivalence on strongly loop-free unital bases (\lk{proposition.A.8.3}{Proposition\nobreakspace A.8.3\null }), $\lambda[m]\cong\lambda\nu L_m\cong L_m$.
\end{proof}

\begin{lemma}[Right Gray cylinders on globes are Steiner nerves]
\label{lem:opmol-gray-cylinder-steiner}
For every $i\geq0$ and every $m\geq0$, the right Gray cylinder $c_i\otimes^{\mathrm{Cam}}[m]$ is gaunt in $\Catn{i+1}$ and isomorphic in $\Gaunt_{i+1}$ (\lk{theorem.A.3.10}{Theorem\nobreakspace A.3.10\null }) to $\nu(G[i]\otimes\lambda[m])$ (\lk{proposition.4.3.25}{Proposition\nobreakspace 4.3.25\null }, \lk{lemma.4.3.27}{Lemma\nobreakspace 4.3.27\null }, \lk{proposition.A.8.1}{Proposition\nobreakspace A.8.1\null }).
\end{lemma}
\begin{proof}[prf:opmol-gray-cylinder-steiner]
The factors $c_i$ and $[m]$ correspond to $G[i]$ and $\lambda[m]$ (\lk{proposition.4.3.25}{Proposition\nobreakspace 4.3.25\null }, \lk{lemma.4.3.27}{Lemma\nobreakspace 4.3.27\null }).
Strong monoidality gives their tensor as the gaunt nerve $\nu(G[i]\otimes\lambda[m])$ (\lk{proposition.4.3.13}{Proposition\nobreakspace 4.3.13\null }).
It lies in $\Catn{i+1}$ by \lk{lemma.4.3.20}{Lemma\nobreakspace 4.3.20\null }.
\end{proof}

\begin{lemma}[Parallel top cells of right cylinders are equal]
\label{lem:opmol-gray-parallel-cells}
For every $i\geq0$ and every $m\geq0$, the restriction map of sets
\[
  \Map\bigl(c_{i+1},\,c_i\otimes^{\mathrm{Cam}}[m]\bigr)\longrightarrow\Map\bigl(\partial c_{i+1},\,c_i\otimes^{\mathrm{Cam}}[m]\bigr)
\]
is injective (\lk{lemma.4.3.28}{Lemma\nobreakspace 4.3.28\null }).
\end{lemma}
\begin{proof}[prf:opmol-gray-parallel-cells]
Set $K=G[i]\otimes\lambda[m]$.

\emph{Step~1: the top differential $d\colon K_{i+1}\to K_i$ is injective.}
By \lk{proposition.4.3.25}{Proposition\nobreakspace 4.3.25\null }, \lk{lemma.4.3.27}{Lemma\nobreakspace 4.3.27\null } and \lk{proposition.A.8.1}{Proposition\nobreakspace A.8.1\null }, we have $G[i]_p=0$ for $p>i$ and $(\lambda[m])_q=0$ for $q>1$.
Hence $K_{i+1}=G[i]_i\otimes(\lambda[m])_1$, which is $0$ when $m=0$, while $K_i=G[i]_0\otimes(\lambda[m])_0$ when $i=0$ and $K_i=(G[i]_i\otimes(\lambda[m])_0)\oplus(G[i]_{i-1}\otimes(\lambda[m])_1)$ when $i\geq1$.
Let $\pr\colon K_i\to G[i]_i\otimes(\lambda[m])_0$ be the direct-summand projection, which equals $\id_{K_0}$ when $i=0$.
For every $z\in(\lambda[m])_1$, the Koszul differential of \lk{proposition.A.8.1}{Proposition\nobreakspace A.8.1\null } gives
\[
  d(g_i\otimes z)=(dg_i)\otimes z+(-1)^i g_i\otimes(dz),
  \qquad
  \pr\bigl(d(g_i\otimes z)\bigr)=(-1)^i g_i\otimes(dz),
\]
where $dg_0=0$ when $i=0$.
When $m=0$, we have $(\lambda[0])_1=0$, so $d\colon(\lambda[0])_1\to(\lambda[0])_0$ is injective.
When $m\geq1$, using the basis $\{v_0,\ldots,v_m\}$ of $(\lambda[m])_0$ and $de_r=v_r-v_{r-1}$ ($1\leq r\leq m$) from \lk{lemma.4.3.27}{Lemma\nobreakspace 4.3.27\null }, every $z=\sum_{r=1}^m a_r e_r\in(\lambda[m])_1$ ($a_r\in\Z$) with $dz=0$ satisfies
\[
  0=\sum_{r=1}^m a_r\,(v_r-v_{r-1})
  =-a_1 v_0+\sum_{r=1}^{m-1}(a_r-a_{r+1})\,v_r+a_m v_m
  \qquad\text{in }(\lambda[m])_0,
\]
which forces $a_1=0$ and $a_{r+1}=a_r$ for $1\leq r<m$, hence $z=0$.
Because $G[i]_i=\Z\cdot g_i$ and $(-1)^i\in\{\pm1\}$, the composite $\pr\circ d\colon K_{i+1}\to G[i]_i\otimes(\lambda[m])_0$ is injective, so $d\colon K_{i+1}\to K_i$ is injective.

\emph{Step~2: parallel $(i+1)$-cells of $\nu K$ coincide.}
By \lk{lemma.4.3.28}{Lemma\nobreakspace 4.3.28\null }, we have $c_i\otimes^{\mathrm{Cam}}[m]\cong\nu K$ in $\Gaunt_{i+1}$, and $\partial c_{i+1}\simeq c_i\amalg_{\partial c_i}c_i$ (\lk{section*.57}{Lemma\nobreakspace 1.1.27\null \nobreakspace\textup{{\textup  {(i)}}\null }}, \lk{notation.1.1.26}{Notation\nobreakspace 1.1.26\null }).
Let $x,y\in(\nu K)_{i+1}$ have the same restriction to $\partial c_{i+1}$, so that $d^-_i x=d^-_i y$ and $d^+_i x=d^+_i y$.
By \lk{proposition.4.3.24}{Proposition\nobreakspace 4.3.24\null }, this yields $x^\delta_k=y^\delta_k$ for all $0\leq k\leq i$ and $\delta\in\{-,+\}$, and $x^\delta_r=y^\delta_r=0$ for all $r>i+1$.
Putting $x_{i+1}=x^-_{i+1}=x^+_{i+1}$ and $y_{i+1}=y^-_{i+1}=y^+_{i+1}$ in $K^*_{i+1}\subseteq K_{i+1}$, we obtain
\[
  d(x_{i+1}-y_{i+1})=(x^+_i-x^-_i)-(y^+_i-y^-_i)=0
  \qquad\text{in }K_i.
\]
Injectivity of $d\colon K_{i+1}\to K_i$ from Step~1 forces $x_{i+1}=y_{i+1}$, hence $x=y$.
\end{proof}

\begin{lemma}[The two-step Campion comparison]
\label{lem:opmol-campion-two-step-comparison}
Use \lk{notation.4.3.17}{Notation\nobreakspace 4.3.17\null }. For a globe $X=c_j$, put $U=X\otimes I$, $T=\Sigma X\otimes[2]$, $T_{01}=\Sigma X\otimes\{0,1\}$, $T_{12}=\Sigma X\otimes\{1,2\}$ and $M=\Sigma X\otimes\{1\}$. Denote the copies of $\kappa_X\colon\Sigma U\to\Sigma X\otimes I$ in $T_{01}$ and $T_{12}$ by $\kappa^{01}$ and $\kappa^{12}$.
Let $l\simeq I$ be the bottom-edge interval in $T_{01}$ from $(-,0)$ to $(-,1)$, and $r\simeq I$ the top-edge interval in $T_{12}$ from $(+,1)$ to $(+,2)$. The endpoint pushouts
\[
  Q=l\vee M\vee r,\qquad
  P_{12}=l\vee T_{12},\qquad
  P_{01}=T_{01}\vee r
\]
are marked at $(-,0),(+,2)$. Write $j_{01}\colon l\vee M\to T_{01}$ and $j_{12}\colon M\vee r\to T_{12}$ for the outside-edge inclusions.
Then the maps
\[
  \phi_{01}=(\id_l\vee\kappa^{12})w^-_U,\qquad
  \phi_1=(w^-_X\vee\id_r)w^+_X,\qquad
  \phi_{12}=(\kappa^{01}\vee\id_r)w^+_U
\]
define a morphism of spans with underlying diagram
\[
  \dg{60}{284.6224pt}{28.36942pt}{28.36942pt}
\]
Its colimit map $e_X\colon\Sigma(X\otimes[2])\to T$ is active and natural in maps of globes, with source bipointing the suspension endpoints and target bipointing the stated outer vertices.
\end{lemma}
\begin{proof}[prf:opmol-campion-two-step-comparison]
The cocone equations in the Campion five-term decomposition (\lk{lemma.4.3.15}{Lemma\nobreakspace 4.3.15\null }) identify $\kappa^{12}$ on the suspension of the terminal end of $U$ with $j_{12}w_X^+$ and $\kappa^{01}$ on the suspension of the initial end with $j_{01}w_X^-$. Naturality of the whiskerings and the first equality of \lk{lemma.4.4.1}{Lemma\nobreakspace 4.4.1\null } then identify the two restrictions of $\phi_{01},\phi_{12}$ to $\Sigma(X\otimes\{1\})$ with $(\id_l\vee j_{12})\phi_1$ and $(j_{01}\vee\id_r)\phi_1$, respectively. This gives the span morphism using the displayed source and target maps.

The spine description $[2]=\{0,1\}\amalg_{\{1\}}\{1,2\}$ (\lk{section*.51}{Proposition\nobreakspace 1.1.21\null \nobreakspace\textup{{\textup  {(ii)}}\null }}), separate colimit preservation and suspension pushout preservation identify the upper pushout with $\Sigma(X\otimes[2])$.
For the lower pushout use $P_{01}\simeq T_{01}\amalg_{l\vee M}Q$ and $P_{12}\simeq(l\vee M)\amalg_M T_{12}$.
Pasting gives $P_{12}\amalg_Q P_{01}\simeq T_{01}\amalg_M T_{12}\simeq T$.
These identifications respect the marked endpoints, and the forgetful functor from bipointed categories preserves these pushouts (\lk{lemma.4.1.6}{Lemma\nobreakspace 4.1.6\null }).
The restrictions of $e_X$ on the two adjacent intervals are the displayed $\phi_{01}$ and $\phi_{12}$ followed by their pushout legs.

The two end intervals and all wedge leg inclusions are natural in maps of globes, as are $w^\pm$ and $\kappa$.
Thus the restrictions of $e_X$ commute with such maps.
The target $T$ is a strict gaunt nerve (\lk{proposition.4.3.13}{Proposition\nobreakspace 4.3.13\null }), so the bipointed mapping spaces into $T$ are discrete and the restriction equalities imply naturality of the colimit maps.
The outer components $\phi_{01}$ and $\phi_{12}$ are whiskerings followed by wedge cobase changes of $\kappa_X$.
The middle component $\phi_1$ is $w^+_X$ followed by the cobase change $w^-_X\vee\id_r$ of $w^-_X$.
All three are active by \lk{lemma.4.3.22}{Lemma\nobreakspace 4.3.22\null } and closure under cobase change and composition (\lk{section*.90}{Corollary\nobreakspace 1.2.16\null \nobreakspace\textup{{\textup  {(i)}}\null }}, \lk{section*.84}{Proposition\nobreakspace 1.2.15\null \nobreakspace\textup{{\textup  {(ii)}}\null }}).
By \lk{lemma.4.3.20}{Lemma\nobreakspace 4.3.20\null } and suspension compatibility these are maps of $\Catn{j+2}$, where a colimit of active maps is active, so $e_X$ is active.
\end{proof}

\begin{proposition}[Activity of the Campion middle face]
\label{prop:opmol-campion-gray-middle-face}
For every $i\geq0$, $c_i\otimes d^1\colon c_i\otimes[1]\to c_i\otimes[2]$ is active in $\Catn{i+1}$, for Campion's tensor. For a globe $X$ the comparison of \lk{lemma.4.3.30}{Lemma\nobreakspace 4.3.30\null } satisfies
\[
  (\Sigma X\otimes d^1)\kappa_X
  =e_X\Sigma(X\otimes d^1).
\]
\end{proposition}
\begin{proof}[prf:opmol-campion-gray-middle-face]
To prove the equality, take $X=c_j$ and induct on $j$. Write $f$ and $g$ for its two sides.
The target $c_{j+1}\otimes^{\mathrm{Cam}}[2]$ is gaunt (\lk{lemma.4.3.28}{Lemma\nobreakspace 4.3.28\null }), and any two parallel $(j+2)$-cells in it coincide (\lk{lemma.4.3.29}{Lemma\nobreakspace 4.3.29\null } with $i=j+1$ and $m=2$).

By \lk{lemma.4.3.19}{Lemma\nobreakspace 4.3.19\null }, suspension presents $\Sigma(X\otimes I)$ as adjoining $c_{j+2}$ to $\Sigma D(d_j)$ along $\partial c_{j+2}$, using the notation of \lk{lemma.4.3.18}{Lemma\nobreakspace 4.3.18\null }. The target is gaunt, so mapping out of this presentation gives a pullback of sets. The top-cell uniqueness just proved reduces equality of $f$ and $g$ to their restrictions to $\Sigma D(d_j)$. By the definition of $D(d_j)$ and separate colimit preservation, its suspension is generated under the bipointed colimit by the two $\Sigma(X\otimes\{h\})$ for $h=0,1$ and the $\Sigma(c_s\otimes I)$ from proper globular faces $\sigma\colon c_s\to X$. The latter list is empty for $j=0$.

On the initial end, $f$ factors through the wedge of the two successive $l$-edges and the suspended globe at interval vertex $2$. Its map to that wedge is $(\nabla_{0,1}\vee\id)w_X^-$. Using $\phi_{01}$ and the restriction of $\kappa^{12}$ on its initial end, $g$ factors through that same wedge by $(\id\vee w_X^-)w_X^-$. These agree by the second equality of \lk{lemma.4.4.1}{Lemma\nobreakspace 4.4.1\null }. On the terminal end the common wedge consists of the suspended globe at interval vertex $0$ and the two successive $r$-edges. The maps to it are $(\id\vee\nabla_{0,1})w_X^+$ and $(w_X^+\vee\id)w_X^+$, which agree by the third equality of that lemma. These factorization formulas use the five-term cocone equations on the two ends and the two span restrictions of \lk{lemma.4.3.30}{Lemma\nobreakspace 4.3.30\null }.
On $\Sigma(c_s\otimes I)$ both restrictions are obtained by applying $\Sigma\sigma\otimes[2]$ to the corresponding maps for $c_s$, by naturality of $e$ and $\kappa$. The induction hypothesis identifies them. This proves the equality for $j$.

For activity, the case $i=0$ is the active $\nabla_{0,1}$ by the unit law (\lk{section*.91}{Corollary\nobreakspace 1.2.16\null \nobreakspace\textup{{\textup  {(ii)}}\null }}). For $i=j+1$, if $X\otimes d^1$ is active for $X=c_j$, then so is its suspension by \lk{proposition.4.1.8}{Proposition\nobreakspace 4.1.8\null } and \lk{section*.374}{Lemma\nobreakspace 4.3.7\null \nobreakspace\textup{{\textup  {(ii)}}\null }}. By the equality, $(\Sigma X\otimes d^1)\kappa_X$ is active since $e_X$ is. Now $\kappa_X$ is active by \lk{lemma.4.3.22}{Lemma\nobreakspace 4.3.22\null }, so left cancellation (\lk{section*.86}{Proposition\nobreakspace 1.2.15\null \nobreakspace\textup{{\textup  {(iv)}}\null }}) in $\Catn{j+2}$ proves that $\Sigma X\otimes d^1$ is active.
\end{proof}

\begin{proposition}[Activity from the middle face of finite cylinders]
\label{prop:gray-campion-activity-from-middle-face}
Use \lk{notation.4.3.17}{Notation\nobreakspace 4.3.17\null }. Suppose
\[
 c_j\otimes d^1\colon c_j\otimes[1]\longrightarrow c_j\otimes[2]
\]
is active in $\Catn{j+1}$ for each $j\geq0$, where $d^1$ sends the endpoints to $0$ and $2$. Then the Campion tensor preserves activity in either variable in all finite stages, and both horizontal maps in the attaching squares of \lk{lemma.4.3.19}{Lemma\nobreakspace 4.3.19\null } are active.
\end{proposition}
\begin{proof}[prf:gray-campion-activity-from-middle-face]
Write $\Sigma$ for the suspension of \lk{lemma.4.3.7}{Lemma\nobreakspace 4.3.7\null }, identified with the usual suspension by its finite-stage comparison. We regard an active arrow at its tensor dimension and use \lk{section*.97}{Lemma\nobreakspace 1.2.18\null \nobreakspace\textup{{\textup  {(i)}}\null }} when moving into a larger stage. The right interval functor preserves colimits by \lk{lemma.4.3.20}{Lemma\nobreakspace 4.3.20\null }, so the class of arrows whose right cylinder is active has the required saturation by \lk{proposition.1.2.15}{Proposition\nobreakspace 1.2.15\null } and \lk{section*.90}{Corollary\nobreakspace 1.2.16\null \nobreakspace\textup{{\textup  {(i)}}\null }}. It is closed under suspension of active arrows: apply the natural five-term pushout of \lk{lemma.4.3.15}{Lemma\nobreakspace 4.3.15\null } to the arrow. The three suspended terms are active by assumption on the cylinder and \lk{proposition.4.1.8}{Proposition\nobreakspace 4.1.8\null }. Each whiskered target term is the wedge of a suspension with an interval, and its arrow is a cobase change of the suspended arrow. The pushout is active. The odd duality of \lk{section*.386}{Lemma\nobreakspace 4.3.14\null \nobreakspace\textup{{\textup  {(ii)}}\null }} exchanges the two cylinder tests and preserves activity by \lk{section*.358}{Proposition\nobreakspace 4.2.2\null \nobreakspace\textup{{\textup  {(ii)}}\null }}.

For the bottom identity collapse $u:c_1\to c_0$, naturality of the right-cylinder quotient in \lk{lemma.4.3.16}{Lemma\nobreakspace 4.3.16\null } gives $(u\otimes I)$ followed by the unit comparison as the composite of the quotient $c_1\otimes I\to\Sigma c_1$ and $\Sigma u$. The quotient collapses a coproduct of two copies of $u$ at its ends by cobase change, and $\Sigma u$ is an identity collapse. Both are active. All other identity collapses follow by suspension, using \lk{lemma.4.1.5}{Lemma\nobreakspace 4.1.5\null }.

For the walking $0$-composition in degree $k\geq1$, let $X=c_{k-1}$ and write $[2]_0=\{0,1,2\}$. Pasting the right-cylinder quotient over the two adjoining intervals identifies $c_k\amalg_{c_0}c_k$ with
\[
 (X\otimes[2])\amalg_{X\otimes[2]_0}[2]_0.
\]
The map $\phi$ induced by $X\otimes d^1$ from the quotient $\Sigma X$ is the walking $0$-composition.
Indeed, the pushout $(X\otimes[m])\amalg_{X\otimes[m]_0}[m]_0$ is functorial in $[m]$ with its discrete set of vertices $[m]_0$.
The codegeneracies $s^0,s^1\colon[2]\to[1]$ therefore induce maps $r^0,r^1\colon c_k\amalg_{c_0}c_k\to\Sigma X$.
The map $r^0$ collapses the first piece to the shared endpoint, where the copy of $X$ has been replaced by $c_0$, and is the identity on the second piece.
The map $r^1$ collapses the second piece and is the identity on the first.
The simplicial identities $s^0d^1=\id_{[1]}=s^1d^1$ give $r^0\phi=\id_{\Sigma X}=r^1\phi$.
Under the fully faithful wreath description of \lk{notation.1.1.12}{Notation\nobreakspace 1.1.12\null } and \lk{section*.50}{Proposition\nobreakspace 1.1.21\null \nobreakspace\textup{{\textup  {(i)}}\null }}, those two equations prescribe the endpoint map $d^1$ and the identity map in each of the two homs; these are the components of the walking composition.

Apply $I\otimes(-)$ to these quotients.
Put $A=I\otimes X$, let $A\to I$ be induced by $X\to c_0$, and let $V=\{0,2\}\subseteq[2]_0$.
By pasting, the tensor of the composition factors through the pushout $(A\otimes[2])\amalg_{A\otimes V}(I\otimes V)$.
Since $d^1$ identifies the vertices of $[1]$ with $V$, the first leg is the cobase change of $A\otimes d^1$ along the quotient map of $A\otimes[1]$ that replaces $A$ by $I$ at both vertices.
The second leg replaces $A$ by $I$ at the vertex $1$, so it is a cobase change of $I\otimes(c_{k-1}\to c_0)$.
The first is active by the assumed globe test and \lk{lemma.4.3.36}{Lemma\nobreakspace 4.3.36\null }, since the functors tensoring with $[1]$ and $[2]$ preserve colimits.
The second is active by the identity-collapse results and duality.
Hence their composite is active.
Duality gives the right-interval assertion for the walking $0$-composition, because odd reversal preserves that generating map up to exchanging the two pieces.
Suspensions yield the walking $i$-compositions for $i>0$ by \lk{lemma.4.1.5}{Lemma\nobreakspace 4.1.5\null }.
Saturation thus proves the right-interval test for all active arrows.

For an active arrow $f$, use the right-cylinder quotient on $c_{j-1}$, tensored on the left by $f$. If $f\otimes c_{j-1}$ is active, then $f\otimes c_j$ is the pushout of active arrows: its nontrivial term is $(f\otimes c_{j-1})\otimes I$, active by the interval test, and the terms with $E$ are coproducts of the inductive arrow or of $f$. The unit starts the induction, and \lk{lemma.4.3.36}{Lemma\nobreakspace 4.3.36\null } extends it from globes to all objects in each finite stage. Odd duality gives the other variable.

Finally, the right-interval attachments are active by \lk{lemma.4.3.21}{Lemma\nobreakspace 4.3.21\null }. In the three-square pasting of \lk{lemma.4.3.19}{Lemma\nobreakspace 4.3.19\null }, the horizontal arrows of the quotient square are cobase changes of the two iterated identity collapses. They are active. Each source comparison induced by taking the pushout-product with a boundary arrow is a colimit of tensors of its active comparison maps with boundary objects and globes, hence is active by the preceding result. Induction on the second degree proves activity of the two horizontal maps in every attaching square, including the unit squares.
\end{proof}

\begin{theorem}[Cell closure from the globe attaching squares]
\label{thm:gray-campion-cell-closure}
Use Campion's tensor $\otimes^{\mathrm{Cam}}$ and the colimit-preserving inclusions of finite stages from \lk{proposition.A.8.7}{Proposition\nobreakspace A.8.7\null } and \lk{proposition.4.3.6}{Proposition\nobreakspace 4.3.6\null }. For every $a,b\geq0$, suppose the pushout-product of the globe boundary arrows $\partial_a,\partial_b$ is given by a pushout square
\[
\dg{61}{130.08292pt}{31.67339pt}{32.66284pt}
\qquad
L_{a,b}=
 (\partial c_a\otimes^{\mathrm{Cam}} c_b)
 \amalg_{\partial c_a\otimes^{\mathrm{Cam}}\partial c_b}
 (c_a\otimes^{\mathrm{Cam}}\partial c_b).
\]
Fix these squares, normalized at $a=0$ or $b=0$ by the unit identifications. Then the tensor preserves freeness and inert maps between free categories, with generator spaces
\[
 \Gen_d(C\otimes^{\mathrm{Cam}}D)\simeq
 \coprod_{a+b=d}\Gen_a(C)\times\Gen_b(D)
\]
naturally for inert maps. The degree of the product of an object in $\Free_m$ and one in $\Free_n$ is bounded by $m+n$.

If, in addition, $\alpha_{a,b}$ is active in every square and the Campion tensor preserves activity in each variable in the finite stages, then for $(P,p)\in\Mol_m$ and $(Q,q)\in\Mol_n$, the tensor with mark $(p\otimes^{\mathrm{Cam}}q)t_{m,n}$ is an $(m+n)$-molecule, functorially in active maps of marked molecules. The tensor of two marked atoms is the atom on their Leibniz boundary with this mark.
\end{theorem}

\begin{proof}[prf:gray-campion-cell-closure]
Write $C_r$ and $D_s$ for the skeletal free categories, with $C_{-1}=D_{-1}=\varnothing$.
Separate colimit preservation makes every product with the empty category empty.
For $d\geq-1$ let $G_d$ be the colimit of $C_r\otimes^{\mathrm{Cam}}D_s$ over the pairs with $r+s\leq d$ or either coordinate $-1$, inside $[-1,m]\times[-1,n]$.
The new pairs of total degree $d$ form an antichain.
Below each $(r,s)$ the span on $(r-1,s)$, $(r-1,s-1)$, and $(r,s-1)$ is final in its strict lower ideal: the elements of that span above each index of the ideal form a singleton or a span with initial object.
Thus, for $0\leq d\leq m+n$, the map $G_{d-1}\to G_d$ attaches the following arrows, indexed by $0\leq r\leq m$ and $0\leq s\leq n$ with $r+s=d$:
\[
 (C_{r-1}\otimes^{\mathrm{Cam}}D_s)
 \amalg_{C_{r-1}\otimes^{\mathrm{Cam}}D_{s-1}}
 (C_r\otimes^{\mathrm{Cam}}D_{s-1})
 \longrightarrow C_r\otimes^{\mathrm{Cam}}D_s .
\]
The skeletal arrows are the free attachments prescribed by \lk{definition.2.1.2}{Definition\nobreakspace 2.1.2\null }. Separate colimit preservation and the pushout-product identities of \lk{section*.413}{Lemma\nobreakspace 4.3.39\null \nobreakspace\textup{{\textup  {(iii)}}\null }} and \lk{section*.414}{Lemma\nobreakspace 4.3.39\null \nobreakspace\textup{{\textup  {(iv)}}\null }}, applied to the Campion tensor, identify each attaching arrow as the cobase change of the given square parametrized by $\Gen_r(C)\times\Gen_s(D)$. In particular the product of the two parameter spaces appears because a tensor preserving colimits in each variable commutes with the two space-indexed coproducts. By the given square, this is the attachment of one $d$-cell for each point of that space of parameters.

Consequently $G_0$ is free on the stated $0$-generators. Inductively $G_d$ belongs to $\Free_d$: both the preceding stage and each span of $d$-cell attachment lie in the full colimit-preserving inclusion $\Catn{d}\hookrightarrow\Catn{\omega}$, and the attaching map is exactly a datum of the next free context (\lk{proposition.4.3.6}{Proposition\nobreakspace 4.3.6\null }, \lk{definition.2.1.2}{Definition\nobreakspace 2.1.2\null }, \lk{lemma.1.1.9}{Lemma\nobreakspace 1.1.9\null }). The construction of the context and its attachments is functorial in computad maps. By \lk{theorem.2.6.2}{Theorem\nobreakspace 2.6.2\null }, these are the inert functors between free categories. The terminal index $(m,n)$ gives $G_{m+n}\simeq C\otimes^{\mathrm{Cam}}D$, proving the free and inert assertions and the generator formula.

Now assume activity as stated. The mark $t_{m,n}$ is a cobase change of $\alpha_{m,n}$, so is active. Composing it with $p\otimes^{\mathrm{Cam}}q$ gives the mark of a free $(m+n)$-category, and bifunctoriality gives its action on marked maps.

For positive-dimensional atoms, let $B\hookrightarrow P$ and $B'\hookrightarrow Q$ be the inert boundary inclusions. Their pushout-product is a cobase change of $\partial_m\mathbin{\square}\partial_n$. On the sources this map is induced by the two marked boundary profiles and the two marked cells, tensored in the three combinations over the Leibniz boundary. The profiles and marks are active, so each such product is active. Their colimit is active by \lk{section*.90}{Corollary\nobreakspace 1.2.16\null \nobreakspace\textup{{\textup  {(i)}}\null }}, hence the new attached sphere is active. The boundary is free of dimension at most $m+n-1$ because its three terms are free in that range, its span legs are inert, and the pushout is computed in the category of computads (\lk{theorem.2.6.2}{Theorem\nobreakspace 2.6.2\null }, \lk{lemma.2.1.7}{Lemma\nobreakspace 2.1.7\null }). Thus the pasted square is the atom attachment of \lk{definition.3.3.1}{Definition\nobreakspace 3.3.1\null }, with cell $(p\otimes^{\mathrm{Cam}}q)t_{m,n}$. If a factor has dimension zero, it is the marked unit and the claim follows from the normalization of the squares.
\end{proof}

\begin{lemma}[Campion's tensor product of molecules]
\label{lem:opmol-campion-molecules-descent}
Let $\otimes^{\mathrm{Cam}}$ be Campion's tensor product on $\Catn{\omega}$ (\lk{proposition.A.8.7}{Proposition\nobreakspace A.8.7\null }).
\begin{enumerate}[label=\textup{(\roman*)}]
  \item\ilb{item:opmol-campion-molecules-descent-closure}
    The hypotheses of \lk{theorem.4.3.33}{Theorem\nobreakspace 4.3.33\null } hold.
    Hence $\otimes^{\mathrm{Cam}}$ preserves free categories, inert maps between them, marked molecules, and marked atoms, with the generator spaces and marks given there.
  \item\ilb{item:opmol-campion-molecules-descent-supports}
    Let $C$ and $D$ be free categories, let $i,j\geq0$, and let $e\in\Gen_i(C)$ and $f\in\Gen_j(D)$ have marked supports $(A,s)$ and $(B,t)$ with inert support maps $j_e\colon A\inertto C$ and $j_f\colon B\inertto D$ (\lk{definition.1.3.1}{Definition\nobreakspace 1.3.1\null }, \lk{proposition.3.3.4}{Proposition\nobreakspace 3.3.4\null }).
    The marked support of the generator $(e,f)$ of $C\otimes^{\mathrm{Cam}}D$ is the product of $(A,s)$ and $(B,t)$, with inert support map $j_e\otimes^{\mathrm{Cam}}j_f$.
  \item\ilb{item:opmol-campion-molecules-descent-monoidal}
    The product of marked molecules extends to a monoidal structure $(\Mol_\omega,\otimes^{\mathrm{alg}},c_0)$ with a strong monoidal realization into $(\Catn{\omega},\otimes^{\mathrm{Cam}},c_0)$.
    It satisfies $\Mol_a\otimes^{\mathrm{alg}}\Mol_b\subseteq\Mol_{a+b}$ for all $a,b\geq0$, and effective dimensions add.
  \item\ilb{item:opmol-campion-molecules-descent-unique}
    Under \lk{hypothesis.25.3.1}{Hypothesis\nobreakspace 25.3.1\null }, the monoidal structure of~\lk{section*.406}{\textup{{\textup  {(iii)}}\null }} with its realization is unique up to contractible choice.
\end{enumerate}
\end{lemma}
\begin{proof}[prf:opmol-campion-molecules-descent]
\emph{Assertion~\lk{section*.404}{\textup{{\textup  {(i)}}\null }}.}
The globe attaching squares are those of \lk{lemma.4.3.19}{Lemma\nobreakspace 4.3.19\null }, and the tensor restricts to finite dimensions by \lk{lemma.4.3.20}{Lemma\nobreakspace 4.3.20\null }.
By \lk{proposition.4.3.31}{Proposition\nobreakspace 4.3.31\null }, the hypothesis of \lk{proposition.4.3.32}{Proposition\nobreakspace 4.3.32\null } holds.
Hence the attaching maps are active, and the tensor preserves active maps in each variable.
These are the hypotheses of \lk{theorem.4.3.33}{Theorem\nobreakspace 4.3.33\null }.

\emph{Assertion~\lk{section*.405}{\textup{{\textup  {(ii)}}\null }}.}
By \lk{proposition.3.3.4}{Proposition\nobreakspace 3.3.4\null }, the marked supports $(A,s)\in\Mol_i$ and $(B,t)\in\Mol_j$ of $e$ and $f$ are an $i$-atom and a $j$-atom, respectively.
For every $m\geq0$, every $Y\in\Cpd_m$, and every $0\leq k\leq m$, the generator map $\gamma\colon\Gen_k(\Free Y)\to\Map(c_k,\Free Y)$ is the top generator map of $Y_{\leq k}$ followed by the equivalence $\Map(c_k,\Free(Y_{\leq k}))\simeq\Map(c_k,\Free Y)$ (\lk{definition.2.1.8}{Definition\nobreakspace 2.1.8\null }, \lk{corollary.2.4.1}{Corollary\nobreakspace 2.4.1\null }), so it is a monomorphism (\lk{proposition.2.5.3}{Proposition\nobreakspace 2.5.3\null }).
The unique top generators of $A$ and $B$ have cells $s$ and $t$ (\lk{definition.3.3.1}{Definition\nobreakspace 3.3.1\null }, \lk{definition.2.1.8}{Definition\nobreakspace 2.1.8\null }), and $j_e\circ s\simeq\gamma(e)$ and $j_f\circ t\simeq\gamma(f)$ (\lk{definition.1.3.1}{Definition\nobreakspace 1.3.1\null }).
By naturality of $\gamma$ along the inert maps $j_e$ and $j_f$ and monomorphicity of $\gamma$ on $C$ and $D$, the maps $j_e$ and $j_f$ send these top generators to $e$ and $f$.
By~\lk{section*.404}{\textup{{\textup  {(i)}}\null }}, the product of $(A,s)$ and $(B,t)$ is an $(i+j)$-atom on $A\otimes^{\mathrm{Cam}}B$, and $j_e\otimes^{\mathrm{Cam}}j_f\colon A\otimes^{\mathrm{Cam}}B\inertto C\otimes^{\mathrm{Cam}}D$ is inert.
By the natural generator formula of \lk{theorem.4.3.33}{Theorem\nobreakspace 4.3.33\null }, the map $j_e\otimes^{\mathrm{Cam}}j_f$ sends the unique top generator of $A\otimes^{\mathrm{Cam}}B$ to $(e,f)$.
The cell of this top generator is the product mark $u:=(s\otimes^{\mathrm{Cam}}t)\circ t_{i,j}$ of \lk{theorem.4.3.33}{Theorem\nobreakspace 4.3.33\null } (\lk{definition.3.3.1}{Definition\nobreakspace 3.3.1\null }, \lk{definition.2.1.8}{Definition\nobreakspace 2.1.8\null }), so naturality of $\gamma$ along $j_e\otimes^{\mathrm{Cam}}j_f$ gives $(j_e\otimes^{\mathrm{Cam}}j_f)\circ u\simeq\gamma(e,f)$.
Since $u$ is active and $j_e\otimes^{\mathrm{Cam}}j_f$ is inert, uniqueness of active--inert factorization (\lk{section*.88}{Proposition\nobreakspace 1.2.15\null \nobreakspace\textup{{\textup  {(vi)}}\null }}) identifies $(A\otimes^{\mathrm{Cam}}B,u)$ as the marked support of $(e,f)$ and $j_e\otimes^{\mathrm{Cam}}j_f$ as its inert support map.

\emph{Assertion~\lk{section*.406}{\textup{{\textup  {(iii)}}\null }}.}
Let $\Mol_\omega=\colim_n\Mol_n$ be the active molecular category, with transition maps given by precomposition of marks with the globular identity collapses.
We equip it with a monoidal structure with unit $c_0$ and a strong monoidal realization into $(\Catn{\omega},\otimes^{\mathrm{Cam}},c_0)$ in which a product of objects in stages $a$ and $b$ is their Campion product in stage $a+b$ with the mark of \lk{theorem.4.3.33}{Theorem\nobreakspace 4.3.33\null }.
Finite iterated products of globes are gaunt strict categories, the nerves of complexes in $\mathsf{St}$ (\lk{proposition.4.3.13}{Proposition\nobreakspace 4.3.13\null }), so their full subcategory has discrete mapping spaces.
The marked-cell assertion of \lk{theorem.4.3.33}{Theorem\nobreakspace 4.3.33\null } makes an iterated product an atom with its unique active mark in the sum degree (\lk{lemma.3.4.5}{Lemma\nobreakspace 3.4.5\null }).

By this uniqueness, the two active marks of a triple product agree after the associativity comparison, and so do the marks of products with the unit.
Let $a'\geq a$ and $b'\geq b$.
The composite of $t_{a',b'}$ with the product of the two globular collapses and the composite of the iterated collapse $c_{a'+b'}\to c_{a+b}$ with $t_{a,b}$ are both active.
Their target has no generators above dimension $a+b$ by~\lk{section*.404}{\textup{{\textup  {(i)}}\null }}, so the first factors through the iterated collapse (\lk{proposition.3.2.5}{Proposition\nobreakspace 3.2.5\null }).
The remaining active map is $t_{a,b}$ by uniqueness of the mark.
These naturality, associativity and unit equations are the axioms of an oplax monoidal functor between discrete strict models.
Thus the globes with the marks $t_{a,b}$ form an oplax monoidal functor on the opposite of the additive ordered monoid of dimensions.

Take $\mathcal U_1$ as the universe of small objects (\lk{convention.1.1.1}{Convention\nobreakspace 1.1.1\null }), and write $\cC$ for $\Catn{\omega}$ with Campion's product.
Let $\cO^\otimes$ be the operad of dimension tuples over the associative operad: an operation $(n_1,\ldots,n_k)\to m$ exists, uniquely over each associative operation, if and only if $\sum_in_i\leq m$.
The opposite of the oplax globe functor is an algebra $G$ with $G(n)=c_n$ in the pullback to $\cO^\otimes$ of the fibrewise opposite of $\cC$ (\lk{proposition.A.7.11}{Proposition\nobreakspace A.7.11\null }).
Its operadic over-slice (\lk{proposition.A.7.9}{Proposition\nobreakspace A.7.9\null }) has fibre $(\cC^{\op})_{/c_n}$ at $n$.
Passing again to fibrewise opposites gives an $\cO$-monoidal $\infty$-category with fibres
\[
  \bigl((\cC^{\op})_{/c_n}\bigr)^{\op}\;\simeq\;\cC_{c_n/}.
\]
By \lk{proposition.A.7.10}{Proposition\nobreakspace A.7.10\null }, the operation $(n_1,\ldots,n_k)\to m$ sends marks $x_i\colon c_{n_i}\to X_i$ to the composite
\[
  c_m\longrightarrow c_{\sum_in_i}\longrightarrow\bigotimes_ic_{n_i}\xrightarrow{\;\bigotimes_ix_i\;}\bigotimes_iX_i
\]
of the collapse, the iterated binary mark and the product of the marks.
The full molecular subcategories $\Mol_n\hookrightarrow\cC_{c_n/}$ are preserved by the collapses (\lk{section*.278}{Theorem\nobreakspace 3.2.3\null \nobreakspace\textup{{\textup  {(iv)}}\null }}) and the products (\lk{theorem.4.3.33}{Theorem\nobreakspace 4.3.33\null }).
Hence they form an $\cO$-monoidal subcategory by \lk{proposition.A.7.6}{Proposition\nobreakspace A.7.6\null }.

Forget the dimension tuple and left Kan extend to the associative operad.
Over an object of arity $k$, the inclusion of the fibre of dimension tuples into the indexing slice is final: a left adjoint sends a tuple over an arrow to its tuple of sums over the target blocks.
Indeed, a tuple $(a_i)$ over $\alpha$ has a map to $(b_j)$ over the identity, and then exactly one, if and only if $\sum_{\alpha(i)=j}a_i\leq b_j$ for every $j$, where empty sums are zero.
The extension is therefore computed by the filtered colimit over $\N^k$ of the products of the molecular categories at those dimensions.
Filtered colimits commute with finite products, and inert projections select the corresponding coordinates, so these values satisfy the Segal condition, with degree one equal to $\colim_n\Mol_n$.
Forgetting the marks defines the strong monoidal realization, since it commutes with the dimension transitions and respects multiplication before the extension.

Finally, when the effective dimensions of the two inputs are $a,b$, the product generator formula of \lk{theorem.4.3.33}{Theorem\nobreakspace 4.3.33\null } gives no generator above $a+b$ and a nonempty product of the two top generator spaces in degree $a+b$.
The characterization of effective dimension in \lk{lemma.23.1.8}{Lemma\nobreakspace 23.1.8\null } now gives the equality.

\emph{Assertion~\lk{section*.407}{\textup{{\textup  {(iv)}}\null }}.}
By~\lk{section*.404}{\textup{{\textup  {(i)}}\null }}, products of marked atoms are atoms, which is the hypothesis of \lk{proposition.25.3.3}{Proposition\nobreakspace 25.3.3\null }.
This proposition gives the uniqueness.
\end{proof}

\subsection{The finite-dimensional tensor}

\begin{notation}[Whiskerings of suspensions]
\label{not:opmol-whiskerings}
For every $X\in\Cat_{(\infty,\omega)}$, write
\[
  w^-_X\colon\Sigma X\longrightarrow c_1\vee\Sigma X=c_1\mathop{\amalg}_{c_0}\Sigma X,
  \qquad
  w^+_X\colon\Sigma X\longrightarrow\Sigma X\vee c_1=\Sigma X\mathop{\amalg}_{c_0}c_1
\]
for the two natural whiskerings with outer endpoints as in \lk{lemma.4.3.15}{Lemma\nobreakspace 4.3.15\null }.
For every $i\geq0$, on the globe $c_i$ these are the globular whiskerings (\lk{section*.50}{Proposition\nobreakspace 1.1.21\null \nobreakspace\textup{{\textup  {(i)}}\null }})
\[
  w^-_{c_i}=(\walkingid^i\mathop{\amalg}_{c_0}\id_{c_{i+1}})\circ\nabla_{0,i+1},
  \qquad
  w^+_{c_i}=(\id_{c_{i+1}}\mathop{\amalg}_{c_0}\walkingid^i)\circ\nabla_{0,i+1}.
\]
\end{notation}

\begin{lemma}[Detecting properties of natural transformations on globes]
\label{lem:opmol-gray-globe-test}
Let $b\geq0$, let $\cD$ be an $\infty$-category admitting small colimits, and let $\mathcal W$ be a class of morphisms of $\cD$ closed under small colimits in $\Fun([1],\cD)$.
Let $F,G\colon\Catn{b}\to\cD$ be functors preserving small colimits, and let $h\colon F\to G$ be a natural transformation.
If $h_{c_r}\in\mathcal W$ for every $0\leq r\leq b$, then $h_D\in\mathcal W$ for every $D\in\Catn{b}$.
In particular, this applies when $\mathcal W$ is the class of equivalences in $\cD$, and when $\cD=\Catn{n}$ ($n\geq0$) and $\mathcal W=\Act$.
\end{lemma}
\begin{proof}[prf:opmol-gray-globe-test]
Let $\cE\subseteq\Catn{b}$ be the full subcategory spanned by the objects $D$ such that $h_D\in\mathcal W$.
Because $F$ and $G$ preserve small colimits and colimits in $\Fun([1],\cD)$ are computed pointwise \cite[{Proposition~7.1.8.2, \href{https://kerodon.net/tag/05QG}{Tag\nobreakspace 05QG}}]{Lur18}, $\cE$ is closed under small colimits in $\Catn{b}$.
Since $c_0,\ldots,c_b\in\cE$, weak generation (\lk{section*.3083}{Proposition\nobreakspace A.3.21\null \nobreakspace\textup{{\textup  {(i)}}\null }}) gives $\cE=\Catn{b}$.
The class of equivalences in $\cD$ is closed under small colimits by functoriality of $\colim$, and $\Act\subseteq\Fun([1],\Catn{n})$ is closed under small colimits by \lk{section*.90}{Corollary\nobreakspace 1.2.16\null \nobreakspace\textup{{\textup  {(i)}}\null }}.
\end{proof}

\begin{lemma}[Globes generate $(\infty,\omega)$-categories]
\label{lem:opmol-globes-colimit-generate}
The smallest full subcategory of $\Cat_{(\infty,\omega)}$ containing $\{c_r:r\geq0\}$ and closed under small colimits is $\Cat_{(\infty,\omega)}$.
\end{lemma}
\begin{proof}[prf:opmol-globes-colimit-generate]
Let $\cE\subseteq\Cat_{(\infty,\omega)}$ be a full subcategory containing $\{c_r:r\geq0\}$ and closed under small colimits.
For every $a\geq0$, the inclusion $i_a\colon\Catn{a}\hookrightarrow\Cat_{(\infty,\omega)}$ preserves small colimits (\lk{proposition.4.3.6}{Proposition\nobreakspace 4.3.6\null }), so $i_a^{-1}(\cE)\subseteq\Catn{a}$ contains $c_0,\ldots,c_a$ and is closed under small colimits; by \lk{section*.3083}{Proposition\nobreakspace A.3.21\null \nobreakspace\textup{{\textup  {(i)}}\null }}, we have $i_a^{-1}(\cE)=\Catn{a}$ and in particular $\Theta_a\subseteq\cE$.
Hence $\Theta=\bigcup_{a\geq0}\Theta_a\subseteq\cE$.
Because $\Cat_{(\infty,\omega)}$ is a reflective localization of $\PSh(\Theta)$ (\lk{proposition.4.3.6}{Proposition\nobreakspace 4.3.6\null }), the reflector $L\colon\PSh(\Theta)\to\Cat_{(\infty,\omega)}$ is essentially surjective, preserves small colimits, and maps representables into $\Theta\subseteq\cE$.
Since every presheaf in $\PSh(\Theta)$ is a small colimit of representables (\cite[{Theorem~8.4.2.1, \href{https://kerodon.net/tag/03W2}{Tag\nobreakspace 03W2}}]{Lur18}, \cite[{Definition~8.4.1.15, \href{https://kerodon.net/tag/03VP}{Tag\nobreakspace 03VP}}]{Lur18}), we conclude that $\cE=\Cat_{(\infty,\omega)}$.
\end{proof}

\begin{definition}[Pushout-products]
\label{def:opmol-pushout-product}
Let $(\cC,\otimes,1_{\cC})$ be a monoidal $\infty$-category admitting small colimits such that $\otimes$ preserves small colimits in each variable, with initial object $\varnothing$.
For morphisms $f\colon A_0\to A_1$ and $g\colon B_0\to B_1$ in $\cC$, their \emph{pushout-product} is the induced morphism
\[
  f\mathbin{\square}g\colon(A_0\otimes B_1)\mathop{\amalg}_{A_0\otimes B_0}(A_1\otimes B_0)\longrightarrow A_1\otimes B_1.
\]
\end{definition}

\begin{lemma}[Pushout-products are unital, associative and stable under cobase change]
\label{lem:opmol-pushout-product}
Let $(\cC,\otimes,1_{\cC})$ be as in \lk{definition.4.3.38}{Definition\nobreakspace 4.3.38\null }, and let $f\colon A_0\to A_1$, $g\colon B_0\to B_1$, and $h\colon C_0\to C_1$ be morphisms of $\cC$.
For $E\in\Spa$ and $A\in\cC$, write $E\times A$ for the colimit of the constant diagram $E\to\cC$ with value $A$, extending \lk{notation.1.1.8}{Notation\nobreakspace 1.1.8\null }, and use this notation pointwise for morphisms of $\cC$.
Then:
\begin{enumerate}[label=\textup{(\roman*)}]
  \item\ilb{item:opmol-pushout-product-unit-products}
  $(\varnothing\to1_{\cC})\mathbin{\square}g\simeq g\simeq g\mathbin{\square}(\varnothing\to1_{\cC})$;
  \item\ilb{item:opmol-pushout-product-associativity-products}
  $(f\mathbin{\square}g)\mathbin{\square}h\simeq f\mathbin{\square}(g\mathbin{\square}h)$;
  \item\ilb{item:opmol-pushout-product-products-preserve-cobase-change}
  if a pushout square $(p_0,p_1)\colon f\to f'$ exhibits $f'\colon A'_0\to A'_1$ as the cobase change of $f$ along $p_0\colon A_0\to A'_0$, then $f'\mathbin{\square}g$ is the cobase change of $f\mathbin{\square}g$ along the map of sources
  \[
    (p_0\otimes\id_{B_1})\mathop{\amalg}_{p_0\otimes\id_{B_0}}(p_1\otimes\id_{B_0})
    \colon(A_0\otimes B_1)\mathop{\amalg}_{A_0\otimes B_0}(A_1\otimes B_0)
    \longrightarrow(A'_0\otimes B_1)\mathop{\amalg}_{A'_0\otimes B_0}(A'_1\otimes B_0)
  \]
  with target map $p_1\otimes\id_{B_1}\colon A_1\otimes B_1\to A'_1\otimes B_1$, naturally in the pushout square $(p_0,p_1)$ and in $g$; likewise, a pushout square $(q_0,q_1)\colon g\to g'$ exhibits $f\mathbin{\square}g'$ as the cobase change of $f\mathbin{\square}g$ along $(\id_{A_0}\otimes q_1)\amalg_{\id_{A_0}\otimes q_0}(\id_{A_1}\otimes q_0)$ with target map $\id_{A_1}\otimes q_1$;
  \item\ilb{item:opmol-pushout-product-parameterized-products}
  for all spaces $E,E'\in\Spa$, $(E\times f)\mathbin{\square}(E'\times g)\simeq(E\times E')\times(f\mathbin{\square}g)$ naturally in $E,E',f,g$.
\end{enumerate}
\end{lemma}
\begin{proof}[prf:opmol-pushout-product]
Let $\mu\colon[1]^2\to[1]$ be minimum.
The pointwise left Kan extension along $\mu$ of $(i,j)\mapsto A_i\otimes B_j$ is $f\mathbin{\square}g$: at $0$ its indexing category is the square with $(1,1)$ removed, and at $1$ the full square has terminal vertex $(1,1)$.
For $f=(\varnothing\to1_{\cC})$, the defining pushout reduces to $B_0\to B_1$ because $\otimes$ preserves initial objects in each variable.
The right unit law follows in the same way, proving~\lk{section*.411}{\textup{{\textup  {(i)}}\null }}.

For~\lk{section*.412}{\textup{{\textup  {(ii)}}\null }}, tensoring with each $C_k$ preserves the colimits defining the first extension.
Thus $(f\mathbin{\square}g)\mathbin{\square}h$ is the iterated left Kan extension of $(i,j,k)\mapsto A_i\otimes B_j\otimes C_k$ along $\mu\times\id$ and then $\mu$.
The successive restriction functors compose to restriction along $(i,j,k)\mapsto\min(i,j,k)$, so their composite left adjoint is left Kan extension along that map \cite[{Corollary~7.3.6.3, \href{https://kerodon.net/tag/030B}{Tag\nobreakspace 030B}}]{Lur18}.
Extending instead along $\id\times\mu$ and then $\mu$ gives $f\mathbin{\square}(g\mathbin{\square}h)$.

For~\lk{section*.413}{\textup{{\textup  {(iii)}}\null }}, the defining colimits show that $(-)\mathbin{\square}g$ preserves colimits of arrows, computed pointwise \cite[{Proposition~7.1.8.2, \href{https://kerodon.net/tag/05QG}{Tag\nobreakspace 05QG}}]{Lur18}, and $\id_A\mathbin{\square}g\simeq\id_{A\otimes B_1}$.
The pushout square $(p_0,p_1)\colon f\to f'$ is the pushout of $f\leftarrow\id_{A_0}\to\id_{A'_0}$ in the arrow category with bottom-right leg $(p_0,p_1)$.
Applying $(-)\mathbin{\square}g$ again gives a pushout along identity arrows whose bottom-right leg has the asserted source and target maps and forms a pushout square in $\cC$ by pushout pasting \cite[{Proposition~7.6.2.40, \href{https://kerodon.net/tag/03FZ}{Tag\nobreakspace 03FZ}}]{Lur18}.
The same argument applies in the second variable.

Finally, $E\times f$ and $E'\times g$ are the colimits of the constant diagrams at $f$ and $g$ indexed by $E$ and $E'$, respectively.
Separate colimit preservation therefore gives~\lk{section*.414}{\textup{{\textup  {(iv)}}\null }} by taking the colimit of the constant diagram at $f\mathbin{\square}g$ indexed by $E\times E'$.
\end{proof}

\begin{theorem}[Gray products of free categories]
\label{thm:opmol-gray-free}
Let $a,b\geq0$, and consider Campion's Gray tensor product $(\Cat_{(\infty,\omega)},\otimes,c_0)$ (\lk{proposition.A.8.7}{Proposition\nobreakspace A.8.7\null }, \lk{lemma.4.3.20}{Lemma\nobreakspace 4.3.20\null }).
\begin{enumerate}[label=\textup{(\roman*)}]
  \item\ilb{item:opmol-gray-free-categories-generators-products}
  For every $C\in\Free_a$ and $D\in\Free_b$, $C\otimes D$ lies in $\Free_{a+b}\hookrightarrow\Catn{a+b}\hookrightarrow\Cat_{(\infty,\omega)}$, with equivalences, natural for inert functors in $C\in(\Free_a)^{\Inert}$ and $D\in(\Free_b)^{\Inert}$,
  \[
    \Gen_k(C\otimes D)\simeq\coprod_{\substack{i+j=k\\ 0\leq i\leq a,\;0\leq j\leq b}}\Gen_i(C)\times\Gen_j(D)
    \qquad(0\leq k\leq a+b).
  \]
  \item\ilb{item:opmol-gray-free-products-preserve-inert-maps}
  If $u\colon C\inertto C'$ in $\Free_a$ and $v\colon D\inertto D'$ in $\Free_b$ are inert, then $u\otimes v\colon C\otimes D\inertto C'\otimes D'$ is inert in $\Free_{a+b}$.
\end{enumerate}
\end{theorem}
\begin{proof}[prf:opmol-gray-free]
The squares of \lk{lemma.4.3.19}{Lemma\nobreakspace 4.3.19\null } verify the attaching hypothesis of \lk{theorem.4.3.33}{Theorem\nobreakspace 4.3.33\null }, whose free and inert conclusions give both assertions.
\end{proof}

\section{Closure of molecules under the Gray product}\label{sec:opmol-gray-closure}

For Campion's tensor, the middle face of the right interval cylinder detects preservation of activity (\lk{proposition.4.3.32}{Proposition\nobreakspace 4.3.32\null }).
The active attaching squares give atoms $c_a\otimes c_b$ (\lk{theorem.4.4.4}{Theorem\nobreakspace 4.4.4\null }) and the product of arbitrary marked molecules (\lk{theorem.4.4.5}{Theorem\nobreakspace 4.4.5\null }).

\begin{lemma}[Whiskerings of globes are associative]
\label{lem:opmol-whiskering-identities}
For every $i\geq0$, the whiskerings $w^-_{c_i}$ and $w^+_{c_i}$ (\lk{notation.4.3.35}{Notation\nobreakspace 4.3.35\null }) satisfy the strict identities of maps of globular sums
\begin{equations*}[c]
  (\id_{c_1}\vee w^+_{c_i})\circ w^-_{c_i}=(w^-_{c_i}\vee\id_{c_1})\circ w^+_{c_i},\\
  (\nabla_{0,1}\vee\id_{c_{i+1}})\circ w^-_{c_i}=(\id_{c_1}\vee w^-_{c_i})\circ w^-_{c_i},
  \qquad
  (\id_{c_{i+1}}\vee\nabla_{0,1})\circ w^+_{c_i}=(w^+_{c_i}\vee\id_{c_1})\circ w^+_{c_i}.
\end{equations*}
\end{lemma}
\begin{proof}[prf:opmol-whiskering-identities]
In the strict globular sums $c_1\vee c_{i+1}\vee c_1$, $c_1\vee c_1\vee c_{i+1}$, and $c_{i+1}\vee c_1\vee c_1$, the three identities are associativity of $\circ_0$ and compatibility of identities with $\circ_0$ (\lk{section*.50}{Proposition\nobreakspace 1.1.21\null \nobreakspace\textup{{\textup  {(i)}}\null }}, \lk{section*.62}{Proposition\nobreakspace 1.1.28\null \nobreakspace\textup{{\textup  {(iii)}}\null }}).
\end{proof}

\begin{theorem}[Gray products of active functors are active]
\label{thm:opmol-gray-active}
Use \lk{notation.4.3.17}{Notation\nobreakspace 4.3.17\null }. Let $a,b\geq0$, let $f\colon A\actto A'$ be an active functor of $\Catn{a}$, and let $g\colon B\actto B'$ be an active functor of $\Catn{b}$.
Then for every $D\in\Catn{b}$, the functors $f\otimes D$ and $D\otimes f$ are active, and $f\otimes g\colon A\otimes B\actto A'\otimes B'$ is active.
\end{theorem}
\begin{proof}[prf:opmol-gray-active]
By \lk{proposition.4.3.31}{Proposition\nobreakspace 4.3.31\null } and \lk{proposition.4.3.32}{Proposition\nobreakspace 4.3.32\null }, the tensor preserves activity in either variable. Thus $f\otimes g\simeq(f\otimes B')\circ(A\otimes g)$ is active by \lk{section*.84}{Proposition\nobreakspace 1.2.15\null \nobreakspace\textup{{\textup  {(ii)}}\null }}.
\end{proof}

\begin{proposition}[The attaching sphere $\alpha_{a,b}$ and the top cell $t_{a,b}$ are active]
\label{prop:opmol-gray-globe-attachment-active}
For all $a,b\geq0$, the pushout square $(\alpha_{a,b},t_{a,b})\colon\mathrm{bd}_{a+b}\to\mathrm{bd}_a\mathbin{\square}\mathrm{bd}_b$ of \lk{lemma.4.3.19}{Lemma\nobreakspace 4.3.19\null } is a pushout in $\Catn{a+b}$,
\[
  \dg{62}{139.85439pt}{31.40543pt}{33.00322pt}
\]
whose horizontal arrows $\alpha_{a,b}$ and $t_{a,b}$ are active.
\end{proposition}
\begin{proof}[prf:opmol-gray-globe-attachment-active]
By \lk{lemma.4.3.20}{Lemma\nobreakspace 4.3.20\null } and \lk{proposition.4.3.6}{Proposition\nobreakspace 4.3.6\null }, the square of \lk{lemma.4.3.19}{Lemma\nobreakspace 4.3.19\null } is a pushout in $\Catn{a+b}$. By \lk{proposition.4.3.31}{Proposition\nobreakspace 4.3.31\null } and \lk{proposition.4.3.32}{Proposition\nobreakspace 4.3.32\null }, its horizontal arrows are active.
\end{proof}

\begin{theorem}[Gray products of globes are atoms]
\label{thm:opmol-gray-globes}
For all $a,b\geq0$, with $\alpha_{a,b}$ and $t_{a,b}$ as in \lk{proposition.4.4.3}{Proposition\nobreakspace 4.4.3\null }, the marked category
\[
  (c_a\otimes c_b,t_{a,b})\simeq\At\bigl(\partial(c_a\otimes c_b),\alpha_{a,b}\bigr)
\]
is an $(a+b)$-atom with boundary profile $\partial(c_a\otimes c_b)$ and top generator cell $t_{a,b}$.
Under the unit equivalences $c_0\otimes c_b\simeq c_b$ and $c_a\otimes c_0\simeq c_a$, it satisfies $t_{0,b}\simeq\id_{c_b}$ and $t_{a,0}\simeq\id_{c_a}$.
\end{theorem}
\begin{proof}[prf:opmol-gray-globes]
\emph{Step~1: the Leibniz boundary $\partial(c_a\otimes c_b)$ is empty when $a=b=0$ and lies in $\Free_{a+b-1}$ when $a+b\geq1$.}
If $a=b=0$, then $\partial c_0=\varnothing$ gives $\partial(c_0\otimes c_0)=\varnothing$.
If $a=0$ and $b\geq1$, then $\partial(c_0\otimes c_b)\simeq\partial c_b\in\Free_{b-1}$ (\lk{lemma.2.1.9}{Lemma\nobreakspace 2.1.9\null }), and likewise $\partial(c_a\otimes c_0)\simeq\partial c_a\in\Free_{a-1}$ for $a\geq1$ and $b=0$ by the right unit law of \lk{proposition.A.8.7}{Proposition\nobreakspace A.8.7\null }.
For $a,b\geq1$, the boundary inclusions $\mathrm{bd}_a\colon\partial c_a\inertto c_a$ and $\mathrm{bd}_b\colon\partial c_b\inertto c_b$ are inert between free categories with $\partial c_a\in\Free_{a-1}$ and $\partial c_b\in\Free_{b-1}$ (\lk{lemma.2.1.9}{Lemma\nobreakspace 2.1.9\null }, \lk{corollary.2.6.9}{Corollary\nobreakspace 2.6.9\null }, \lk{corollary.2.6.11}{Corollary\nobreakspace 2.6.11\null }).
By \lk{theorem.4.3.40}{Theorem\nobreakspace 4.3.40\null }\lk{section*.416}{\textup{{\textup  {(i)}}\null }}--\lk{section*.417}{\textup{{\textup  {(ii)}}\null }}, the Leibniz span lies in $(\Free_{a+b-1})^{\Inert}$, so its pushout is computed in $\Cpd_{a+b-1}$ and lies in $\Free_{a+b-1}$ (\lk{theorem.2.6.2}{Theorem\nobreakspace 2.6.2\null }, \lk{lemma.2.1.7}{Lemma\nobreakspace 2.1.7\null }).

\emph{Step~2: the atom.}
By Step~1 and \lk{proposition.4.4.3}{Proposition\nobreakspace 4.4.3\null }, $(c_a\otimes c_b,t_{a,b})\simeq\At(\partial(c_a\otimes c_b),\alpha_{a,b})$ is an $(a+b)$-atom with top generator cell $t_{a,b}$ (\lk{definition.3.3.1}{Definition\nobreakspace 3.3.1\null }, \lk{proposition.3.3.4}{Proposition\nobreakspace 3.3.4\null }, \lk{notation.2.6.4}{Notation\nobreakspace 2.6.4\null }).
Since $c_b$ and $c_a$ are atoms, \lk{lemma.3.4.5}{Lemma\nobreakspace 3.4.5\null } yields $t_{0,b}\simeq\id_{c_b}$ and $t_{a,0}\simeq\id_{c_a}$.
\end{proof}

\begin{theorem}[Gray products of molecules, atoms, and generator supports]
\label{thm:opmol-gray-molecules}
Let $a,b\geq0$, with the active atomic marks $t_{k,l}\colon c_{k+l}\actto c_k\otimes c_l$ of \lk{theorem.4.4.4}{Theorem\nobreakspace 4.4.4\null }.
\begin{enumerate}[label=\textup{(\roman*)}]
  \item\ilb{item:opmol-gray-molecules-products-marked}
  For every $(P,p)\in\Mol_a$ and $(Q,q)\in\Mol_b$, the composite
  \[
    c_{a+b}\xactto[t_{a,b}]c_a\otimes c_b\xrightarrow{\ p\otimes q\ }P\otimes Q
  \]
  is active.
  Hence $(P\otimes Q,(p\otimes q)\circ t_{a,b})$ lies in $\Mol_{a+b}$ with $\Gen_{a+b}(P\otimes Q)\simeq\Gen_a(P)\times\Gen_b(Q)$, defining a bifunctor $\otimes\colon\Mol_a\times\Mol_b\to\Mol_{a+b}$.
  \item\ilb{item:opmol-gray-molecules-products-atoms}
  If $P=\At(B)\in\Mol_a$ and $Q=\At(B')\in\Mol_b$ are atoms (with $B\in\partial\Mol_a$ and $B'\in\partial\Mol_b$), then $P\otimes Q$ is an $(a+b)$-atom with boundary profile $(B\otimes Q)\amalg_{B\otimes B'}(P\otimes B')$.
  \item\ilb{item:opmol-gray-molecules-support-tensor-product-generator}
  For every generator $e$, including those of degree~$0$, write $\Supp(e):=\Supp(\gamma(e))$, $s_e:=s_{\gamma(e)}$ and $j_e:=j_{\gamma(e)}$ (\lk{definition.1.3.1}{Definition\nobreakspace 1.3.1\null }).
  For all $0\leq k\leq a$, $0\leq l\leq b$, $C\in\Free_a$, $D\in\Free_b$, $e\in\Gen_k(C)$, and $e'\in\Gen_l(D)$, the generator of $C\otimes D$ indexed by $(e,e')$ in \lk{section*.416}{Theorem\nobreakspace 4.3.40\null \nobreakspace\textup{{\textup  {(i)}}\null }} has cell $(\gamma(e)\otimes\gamma(e'))\circ t_{k,l}$ and marked support
  \[
    \bigl(\Supp(e)\otimes\Supp(e'),\ (s_e\otimes s_{e'})\circ t_{k,l}\bigr).
  \]
\end{enumerate}
\end{theorem}
\begin{proof}[prf:opmol-gray-molecules]
By \lk{lemma.4.3.19}{Lemma\nobreakspace 4.3.19\null }, \lk{proposition.4.4.3}{Proposition\nobreakspace 4.4.3\null }, and \lk{theorem.4.4.2}{Theorem\nobreakspace 4.4.2\null }, the hypotheses of \lk{theorem.4.3.33}{Theorem\nobreakspace 4.3.33\null } hold for these squares.
Its marked conclusions give assertions~\lk{section*.423}{\textup{{\textup  {(i)}}\null }} and~\lk{section*.424}{\textup{{\textup  {(ii)}}\null }}.
By \lk{section*.405}{Lemma\nobreakspace 4.3.34\null \nobreakspace\textup{{\textup  {(ii)}}\null }}, the marked support of $(e,e')$ is the product of the two marked supports.
Its inert support map is $j_e\otimes j_{e'}$.
Composing it with the product mark gives $(\gamma(e)\otimes\gamma(e'))\circ t_{k,l}$, as required.
\end{proof}

In the strict setting, Hadzihasanovic proves that the Gray product of molecules of regular directed complexes is again a molecule \cite[{Proposition~7.2.16}]{Had24}.
The strict tensor on augmented directed complexes is Steiner's tensor (\lk{proposition.A.8.1}{Proposition\nobreakspace A.8.1\null }).

\begin{remark}[Gray products of strict molecules]
\label{rem:opmol-gray-strict-molecules}
\cite[{Proposition~7.2.16}]{Had24} proves closure of regular directed molecules under the Gray product.
It also decomposes the $n$-boundaries of a Gray product for $n\geq1$, and the Gray product itself along a pasting decomposition of one factor into two submolecules.

Let $P$ and $Q$ be oriented graded posets whose augmentations are oriented thin and in which every element has finitely many immediate predecessors.
The finiteness makes the boundary of every element a finite sum, so $P$ and $Q$ have augmented directed complexes \cite[{Definition~11.1.6}]{Had24}.
Both conditions pass to the Gray product of $P$ and $Q$: its augmentation is oriented thin \cite[{Proposition~7.2.4}]{Had24}, and an immediate predecessor of $(x,y)$ replaces one coordinate by an immediate predecessor \cite[{Definition~7.2.1}]{Had24}.
The map $(x,y)\mapsto x\otimes y$ identifies the augmented directed complex of the Gray product with Steiner's tensor product of the complexes of $P$ and $Q$ (\cite[{Proposition~11.1.10}]{Had24}, \lk{proposition.A.8.1}{Proposition\nobreakspace A.8.1\null }).
\end{remark}

\begin{corollary}[Gray cubes are gaunt atoms]
\label{cor:opmol-gray-cubes}
For every $n\geq0$, the $n$-dimensional Gray cube $c_1^{\otimes n}$ is a gaunt $n$-atom with contractible groupoid completion and, for every $0\leq k\leq n$, exactly $2^{n-k}\binom{n}{k}$ generators of dimension~$k$.
\end{corollary}
\begin{proof}[prf:opmol-gray-cubes]
We induct on $n\geq0$, the base case $c_1^{\otimes0}=c_0$ being a gaunt $0$-atom with $\abs{c_0}\simeq\ast$ and $\Gen_0(c_0)\simeq\ast$.
For $n\geq1$, \lk{section*.424}{Theorem\nobreakspace 4.4.5\null \nobreakspace\textup{{\textup  {(ii)}}\null }} applied to $c_1^{\otimes(n-1)}$ and the $1$-atom $c_1$ exhibits $c_1^{\otimes n}$ as an $n$-atom, which is gaunt by \lk{proposition.4.3.13}{Proposition\nobreakspace 4.3.13\null } and, being a molecule, has contractible groupoid completion by \lk{section*.326}{Proposition\nobreakspace 3.5.1\null \nobreakspace\textup{{\textup  {(ii)}}\null }}.
Since $\Gen_0(c_1)\simeq\{-,+\}$ and $\Gen_1(c_1)\simeq\ast$ (\lk{lemma.2.1.9}{Lemma\nobreakspace 2.1.9\null }), \lk{section*.416}{Theorem\nobreakspace 4.3.40\null \nobreakspace\textup{{\textup  {(i)}}\null }} gives
\[
  \Gen_k(c_1^{\otimes n})\simeq\bigl(\Gen_k(c_1^{\otimes(n-1)})\times\{-,+\}\bigr)\amalg\bigl(\Gen_{k-1}(c_1^{\otimes(n-1)})\times\ast\bigr)
\]
(omitting the first summand at $k=n$ and the second at $k=0$), a discrete set of cardinality $2\cdot2^{n-1-k}\binom{n-1}{k}+2^{n-k}\binom{n-1}{k-1}=2^{n-k}\binom{n}{k}$.
\end{proof}

\begin{remark}[Gray cubes and cartesian powers]
\label{rem:opmol-gray-cubes}
By contrast with \lk{corollary.4.4.7}{Corollary\nobreakspace 4.4.7\null }, for every $n\geq2$ the cartesian product $c_1^{\times n}$ is not free.
The case $n=2$ is \lk{proposition.4.3.1}{Proposition\nobreakspace 4.3.1\null }.
For $n\geq3$, fixing the last $n-2$ coordinates at $0\in c_1$ embeds the commutative square of $c_1^{\times2}$ into $c_1^{\times n}$, where its four edges remain primitive because $\id_0$ in $[1]$ factors only as $\id_0\circ_0\id_0$; weighted degree additivity (\lk{section*.184}{Lemma\nobreakspace 2.4.16\null \nobreakspace\textup{{\textup  {(i)}}\null }}) therefore rules out freeness just as for $n=2$.
In Part~IV we realize $c_1^{\otimes n}$ geometrically as an alternating escaping diagram and lift Campion's Gray tensor product to pasting diagrams (\lk{proposition.25.6.17}{Proposition\nobreakspace 25.6.17\null }, \lk{theorem.25.7.2}{Theorem\nobreakspace 25.7.2\null }).
\end{remark}

\endgroup 
\begingroup 
\nn{}

\chapter{The nerve theorem}\label{chap:nerve-theorem}

The nerve of an $(\infty,n)$-category $D$ records the spaces $\Map(P,D)$ for objects $P$ of the full molecule category $\underline{\Mol}_n$.
Binary composition of molecules gives a pullback condition on these spaces.
Presheaves satisfying this condition are the algebras of the free-category monad $\Tmon{n}=U_n\Free$ (\lk{theorem.5.4.1}{Theorem\nobreakspace 5.4.1\null }).
Restriction to the globular molecules $\Theta_n$ determines such a presheaf (\lk{section*.526}{Theorem\nobreakspace 5.4.1\null \nobreakspace\textup{{\textup  {(ii)}}\null }}).
In each dimension $k\geq1$, the collar theorem recovers its values on $k$-atoms from globes and lower-dimensional faces (\lk{theorem.5.2.12}{Theorem\nobreakspace 5.2.12\null }).
The Segal condition recovers its values on composites.
Without completeness, the Segal presheaves on $\Theta_n$ are the flagged $(\infty,n)$-categories (\lk{theorem.5.3.28}{Theorem\nobreakspace 5.3.28\null }).
Completeness on $\Theta_n$ characterizes the algebras that arise from $(\infty,n)$-categories (\lk{section*.527}{Theorem\nobreakspace 5.4.1\null \nobreakspace\textup{{\textup  {(iii)}}\null }}).
Every free $\Tmon{n}$-algebra lies in this image (\lk{corollary.5.4.2}{Corollary\nobreakspace 5.4.2\null }).
Berger's active--inert factorization system on $\Theta_n$ is the restriction of the active--inert factorization system on $\Catn{n}$ (\lk{corollary.5.3.16}{Corollary\nobreakspace 5.3.16\null }).

This chapter relies on \lk{section.A.3}{Section\nobreakspace A.3\null }, \lk{section.A.6}{Section\nobreakspace A.6\null }, and \lk{section.A.7}{Section\nobreakspace A.7\null } of the literature appendix.

\section{Full molecules, Segal presheaves, and polynomiality}\label{sec:nerve-molecules}

\begin{definition}[The full category of molecules]
\label{def:nerve-molecule-pattern}
Let $n\geq0$.
Let $\underline{\Mol}_n\hookrightarrow\Catn{n}$ be the full subcategory spanned by the underlying categories $P\in\Free_n$ of $n$-molecules $(P,p)\in\Mol_n$ (\lk{definition.3.1.1}{Definition\nobreakspace 3.1.1\null }).
Write $\Act$ and $\Inert$ for the restrictions to $\underline{\Mol}_n$ of the classes in $\Catn{n}$.
\end{definition}

\begin{lemma}[Basic properties of $\underline{\Mol}_n$]
\label{lem:nerve-molecule-pattern-properties}
Let $n\geq0$.
The category of \lk{definition.5.1.1}{Definition\nobreakspace 5.1.1\null } has the following properties.
\begin{enumerate}[label=\textup{(\roman*)}]
  \item\ilb{item:nerve-molecule-pattern-properties-objects-dimensional-closure}
  For every $0\leq k\leq n$ and $S\in\Mol_k$, the underlying category of $S$ belongs to $\underline{\Mol}_n$.
  For every $0\leq k\leq n$, every $k$-atom and every globe $c_k$ belongs to $\underline{\Mol}_n$.
  If $P\in\underline{\Mol}_n$ and $a\colon P\actto Q$ is an active functor in $\Free_n$, then $Q\in\underline{\Mol}_n$.
  \item\ilb{item:nerve-molecule-pattern-properties-essential-smallness}
  The category $\underline{\Mol}_n$ is essentially small.
  \item\ilb{item:nerve-molecule-pattern-properties-inherited-active-inert-factorization-system}
  The classes $(\Act,\Inert)$ restrict to an orthogonal factorization system on $\underline{\Mol}_n$.
  \item\ilb{item:nerve-molecule-pattern-properties-atoms-elementary-inert-objects}
  Under $\Free\colon\Cpd_n\xrightarrow{\simeq}(\Free_n)^{\Inert}$, the inclusion $\Atom_n\hookrightarrow\Cpd_n$ identifies with the full subcategory of $(\underline{\Mol}_n)^{\Inert}$ spanned by the $k$-atoms for $0\leq k\leq n$.
\end{enumerate}
\end{lemma}
\begin{proof}[prf:nerve-molecule-pattern-properties]
\emph{Assertion~\lk{section*.428}{\textup{{\textup  {(i)}}\null }}.}
For $S\in\Mol_k$, its identity extension $(\walkingid^{n-k})^*S\in\Mol_n$ has the same underlying category (\lk{section*.278}{Theorem\nobreakspace 3.2.3\null \nobreakspace\textup{{\textup  {(iv)}}\null }}, \lk{lemma.3.1.9}{Lemma\nobreakspace 3.1.9\null }).
Atoms and globes are molecules in their respective dimensions.
Now let $P\in\underline{\Mol}_n$ and let $a\colon P\actto Q$ be an active functor in $\Free_n$.
By \lk{definition.5.1.1}{Definition\nobreakspace 5.1.1\null } and \lk{definition.3.1.1}{Definition\nobreakspace 3.1.1\null }, $P$ admits an active mark $c_n\actto P$.
Composing this mark with $a$ yields an active mark $c_n\actto Q$ (\lk{section*.84}{Proposition\nobreakspace 1.2.15\null \nobreakspace\textup{{\textup  {(ii)}}\null }}), so $Q\in\underline{\Mol}_n$.

\emph{Assertion~\lk{section*.429}{\textup{{\textup  {(ii)}}\null }}.}
The category $\underline{\Mol}_n\hookrightarrow\Free_n\hookrightarrow\Catn{n}$ is full, and $\Mol_n^{\simeq}$ is small (\lk{corollary.3.1.17}{Corollary\nobreakspace 3.1.17\null }).
Hence $\underline{\Mol}_n$ is essentially small \cite[{Proposition~4.9.7.7, \href{https://kerodon.net/tag/03TW}{Tag\nobreakspace 03TW}}]{Lur18}.

\emph{Assertion~\lk{section*.430}{\textup{{\textup  {(iii)}}\null }}.}
Let $P,Q\in\underline{\Mol}_n$ and factor a functor $f\colon P\to Q$ as
\[
  P\xactto[a]S\xinertto[b]Q
\]
in $\Free_n$ (\lk{corollary.2.6.8}{Corollary\nobreakspace 2.6.8\null }).
By \lk{section*.428}{\textup{{\textup  {(i)}}\null }}, $S\in\underline{\Mol}_n$.
The factorization and its orthogonality therefore restrict to this full subcategory.

\emph{Assertion~\lk{section*.431}{\textup{{\textup  {(iv)}}\null }}.}
Apply \lk{theorem.2.6.2}{Theorem\nobreakspace 2.6.2\null } to the atomic inclusion of \lk{definition.3.3.2}{Definition\nobreakspace 3.3.2\null }.
By \lk{section*.428}{\textup{{\textup  {(i)}}\null }}, all its objects lie in $\underline{\Mol}_n$.
\end{proof}

\begin{definition}[Binary composite cocones]
\label{def:nerve-molecule-cocones}
Let $n\geq0$, let $0\leq i<k\leq n$, and let $P,Q\in\Mol_k$ be composable $k$-molecules with common $i$-face $R=\partial_i^+P\simeq\partial_i^-Q\in\Mol_i$, regarded as objects of $\underline{\Mol}_n$ by \lk{section*.428}{Lemma\nobreakspace 5.1.2\null \nobreakspace\textup{{\textup  {(i)}}\null }}.
The \emph{binary composite cocone} of $Q\circ_iP$ is the square of inert functors
\[
  \dg{63}{84.6318pt}{27.48135pt}{27.48135pt}
\]
of \lk{section*.277}{Theorem\nobreakspace 3.2.3\null \nobreakspace\textup{{\textup  {(iii)}}\null }}.
\end{definition}

\begin{lemma}[Binary composite cocones are pushouts]
\label{lem:nerve-cocone-pushout}
Let $n\geq0$.
For every binary composite cocone $Q\circ_iP=P\amalg_RQ$ in $\underline{\Mol}_n$ (\lk{definition.5.1.3}{Definition\nobreakspace 5.1.3\null }), the square of generating computads
\[
  \dg{64}{141.49234pt}{29.03859pt}{29.03859pt}
\]
is a pushout in $\Cpd_n$, and the cocone is a pushout in $\Catn{n}$, hence in $\underline{\Mol}_n$.
\end{lemma}
\begin{proof}[prf:nerve-cocone-pushout]
Let $P,Q\in\Mol_k$ with $0\leq i<k\leq n$.
By \lk{section*.277}{Theorem\nobreakspace 3.2.3\null \nobreakspace\textup{{\textup  {(iii)}}\null }}, the generating computads of the cocone form a pushout in $\Cpd_k$.
Extension by empty generators $\mathrm{incl}\colon\Cpd_k\to\Cpd_n$ is a left adjoint with $\Free\circ\mathrm{incl}\simeq\iota\circ\Free$ (\lk{lemma.2.1.7}{Lemma\nobreakspace 2.1.7\null }).
By \lk{theorem.2.6.2}{Theorem\nobreakspace 2.6.2\null }, it therefore carries this pushout to the displayed square in $\Cpd_n$.
Since $\Free\colon\Cpd_n\to\Catn{n}$ preserves pushouts (\lk{lemma.2.1.7}{Lemma\nobreakspace 2.1.7\null }), the cocone is a pushout in $\Catn{n}$, and hence in the full subcategory $\underline{\Mol}_n$.
\end{proof}

\begin{definition}[Segal presheaves on molecules]
\label{def:nerve-molecule-segal}
Let $n\geq0$.
A presheaf $F\in\PSh(\underline{\Mol}_n)$ is \emph{Segal} if for every $P\in\underline{\Mol}_n$, the functor $(\Atom_n)_{/\Gen(P)}\to(\underline{\Mol}_n)^{\Inert}_{/P}$, $(\Gen(A)\to\Gen(P))\mapsto(A\inertto P)$, given by \lk{section*.431}{Lemma\nobreakspace 5.1.2\null \nobreakspace\textup{{\textup  {(iv)}}\null }} and \lk{theorem.3.3.12}{Theorem\nobreakspace 3.3.12\null }, induces an equivalence of spaces
\[
  F(P)\xrightarrow{\ \simeq\ }\lim_{(A\inertto P)\in((\Atom_n)_{/\Gen(P)})^{\op}}F(A).
\]
Write $\Seg(\underline{\Mol}_n)\hookrightarrow\PSh(\underline{\Mol}_n)$ for the full subcategory spanned by the Segal presheaves.
\end{definition}

\begin{lemma}[Right Kan extension from atoms]
\label{lem:nerve-atom-right-kan-extension}
Let $n\geq0$, and let $u\colon\Atom_n\hookrightarrow(\underline{\Mol}_n)^{\Inert}$ be the full inclusion (\lk{section*.431}{Lemma\nobreakspace 5.1.2\null \nobreakspace\textup{{\textup  {(iv)}}\null }}).
\begin{enumerate}[label=\textup{(\roman*)}]
  \item\ilb{item:nerve-atom-rke-formula}
  For every $X\in\Cpd_n\simeq\PSh(\Atom_n)$ (\lk{theorem.3.3.12}{Theorem\nobreakspace 3.3.12\null }) and every $P\in\underline{\Mol}_n$, the right Kan extension $\Ran_{u^{\op}}X\in\PSh((\underline{\Mol}_n)^{\Inert})$ satisfies
  \[
    (\Ran_{u^{\op}}X)(P)\simeq\Map_{\Cpd_n}\bigl(\Gen(P),X\bigr),
  \]
  naturally in $P\in(\underline{\Mol}_n)^{\Inert,\op}$ and $X\in\Cpd_n$.
  \item\ilb{item:nerve-atom-rke-segal}
  A presheaf $F\in\PSh(\underline{\Mol}_n)$ belongs to $\Seg(\underline{\Mol}_n)$ (\lk{definition.5.1.5}{Definition\nobreakspace 5.1.5\null }) if and only if the unit $F|_{(\underline{\Mol}_n)^{\Inert,\op}}\to\Ran_{u^{\op}}(F|_{\Atom_n^{\op}})$ of $u^*\dashv\Ran_{u^{\op}}$ is an equivalence.
\end{enumerate}
\end{lemma}
\begin{proof}[prf:nerve-atom-right-kan-extension]
\emph{Assertion~\lk{section*.434}{\textup{{\textup  {(i)}}\null }}.}
Let $X\in\Cpd_n\simeq\PSh(\Atom_n)$ and $P\in\underline{\Mol}_n$.
Using $\Gen=\Free^{-1}$ on $(\underline{\Mol}_n)^{\Inert}$ (\lk{theorem.2.6.2}{Theorem\nobreakspace 2.6.2\null }), the canonical colimit $\Gen(P)\simeq\colim_{(\Atom_n)_{/\Gen(P)}}\Gen(A)$ in $\Cpd_n$ (\lk{corollary.3.3.19}{Corollary\nobreakspace 3.3.19\null }) yields
\[
  \Map_{\Cpd_n}\bigl(\Gen(P),X\bigr)
  \simeq\lim_{((\Atom_n)_{/\Gen(P)})^{\op}}X(A),
\]
naturally in $P\in(\underline{\Mol}_n)^{\Inert,\op}$ and $X\in\Cpd_n$.
By the pointwise right Kan extension criterion (\cite[{Proposition~7.3.5.1, \href{https://kerodon.net/tag/0300}{Tag\nobreakspace 0300}}]{Lur18} and the dual of \cite[{Corollary~7.3.6.15, \href{https://kerodon.net/tag/030S}{Tag\nobreakspace 030S}}]{Lur18}), this identifies $P\mapsto\Map_{\Cpd_n}(\Gen(P),X)$ with $\Ran_{u^{\op}}X$.

\emph{Assertion~\lk{section*.435}{\textup{{\textup  {(ii)}}\null }}.}
Restriction $u^*$ is left adjoint to $\Ran_{u^{\op}}$ (the dual of \cite[{Corollary~7.3.6.3, \href{https://kerodon.net/tag/030B}{Tag\nobreakspace 030B}}]{Lur18}).
By \lk{section*.434}{\textup{{\textup  {(i)}}\null }}, for every $F\in\PSh(\underline{\Mol}_n)$ and every $P\in\underline{\Mol}_n$, the component at $P$ of the unit $F|_{(\underline{\Mol}_n)^{\Inert,\op}}\to\Ran_{u^{\op}}(F|_{\Atom_n^{\op}})$ is the comparison map $F(P)\to\lim_{((\Atom_n)_{/\Gen(P)})^{\op}}F(A)$ of \lk{definition.5.1.5}{Definition\nobreakspace 5.1.5\null }.
Hence $F\in\Seg(\underline{\Mol}_n)$ if and only if the unit is an equivalence.
\end{proof}

\begin{notation}[The restricted nerve]
\label{not:nerve-restricted-nerve}
Let $n\geq0$.
Using the full inclusion $\underline{\Mol}_n\hookrightarrow\Catn{n}$ of \lk{definition.5.1.1}{Definition\nobreakspace 5.1.1\null }, define the \emph{restricted nerve} by
\[
  N_{\underline{\Mol}_n}\colon\Catn{n}\longrightarrow\PSh(\underline{\Mol}_n),
  \qquad N_{\underline{\Mol}_n}(D)(P)=\Map(P,D),
\]
and write $\yo\colon\underline{\Mol}_n\hookrightarrow\PSh(\underline{\Mol}_n)$ for the Yoneda embedding.
\end{notation}

\begin{proposition}[Nerves of higher categories are Segal]
\label{prop:nerve-nerves-segal}
Let $n\geq0$.
For every $D\in\Catn{n}$, the restricted nerve $N_{\underline{\Mol}_n}(D)$ (\lk{notation.5.1.7}{Notation\nobreakspace 5.1.7\null }) belongs to $\Seg(\underline{\Mol}_n)$.
In particular, for every $P\in\underline{\Mol}_n$, $\yo(P)\in\Seg(\underline{\Mol}_n)$.
\end{proposition}
\begin{proof}[prf:nerve-nerves-segal]
For every $P\in\underline{\Mol}_n$, \lk{corollary.3.3.19}{Corollary\nobreakspace 3.3.19\null } gives $P\simeq\colim_{(\Atom_n)_{/\Gen(P)}}A$ in $\Catn{n}$.
Applying $\Map(-,D)\colon\Catn{n}^{\op}\to\Spa$ carries this colimit to the limit
\[
  \Map(P,D)\xrightarrow{\ \simeq\ }\lim_{((\Atom_n)_{/\Gen(P)})^{\op}}\Map(A,D),
\]
so $N_{\underline{\Mol}_n}(D)\in\Seg(\underline{\Mol}_n)$ (\lk{definition.5.1.5}{Definition\nobreakspace 5.1.5\null }).
Because $\underline{\Mol}_n\hookrightarrow\Catn{n}$ is full (\lk{definition.5.1.1}{Definition\nobreakspace 5.1.1\null }), $\yo(P)\simeq N_{\underline{\Mol}_n}(P)\in\Seg(\underline{\Mol}_n)$.
\end{proof}

\begin{theorem}[Composite characterization of molecule Segal presheaves]
\label{thm:nerve-composite-segal}
Let $n\geq0$.
A presheaf $F\in\PSh(\underline{\Mol}_n)$ belongs to $\Seg(\underline{\Mol}_n)$ (\lk{definition.5.1.5}{Definition\nobreakspace 5.1.5\null }) if and only if $F$ sends every binary composite cocone (\lk{definition.5.1.3}{Definition\nobreakspace 5.1.3\null }) to a pullback square in $\Spa$.
\end{theorem}
\begin{proof}[prf:nerve-composite-segal]
Let $u\colon\Atom_n\hookrightarrow(\underline{\Mol}_n)^{\Inert}$ be the full inclusion (\lk{section*.431}{Lemma\nobreakspace 5.1.2\null \nobreakspace\textup{{\textup  {(iv)}}\null }}).
Let $F\in\PSh(\underline{\Mol}_n)$, let $X_F\in\Cpd_n$ correspond to $F|_{\Atom_n^{\op}}\in\PSh(\Atom_n)$ under \lk{theorem.3.3.12}{Theorem\nobreakspace 3.3.12\null }, put $G:=\Ran_{u^{\op}}(F|_{\Atom_n^{\op}})$, and let $\eta\colon F|_{(\underline{\Mol}_n)^{\Inert,\op}}\to G$ be the unit of $u^*\dashv\Ran_{u^{\op}}$.
By \lk{lemma.5.1.6}{Lemma\nobreakspace 5.1.6\null }, $G(P)\simeq\Map_{\Cpd_n}(\Gen(P),X_F)$ naturally in $P\in(\underline{\Mol}_n)^{\Inert,\op}$, and $F\in\Seg(\underline{\Mol}_n)$ if and only if $\eta$ is an equivalence.

\emph{Step~1: Segal presheaves send binary composite cocones to pullbacks.}
For every binary composite cocone $Q\circ_iP=P\amalg_RQ$, we have $\Gen(Q\circ_iP)\simeq\Gen(P)\amalg_{\Gen(R)}\Gen(Q)$ in $\Cpd_n$ (\lk{lemma.5.1.4}{Lemma\nobreakspace 5.1.4\null }).
Hence $G\simeq\Map_{\Cpd_n}(\Gen(-),X_F)$ sends this cocone to a pullback square in $\Spa$.
If $F\in\Seg(\underline{\Mol}_n)$, then $\eta$ is an equivalence, so $F$ also sends every binary composite cocone to a pullback square in $\Spa$.

\emph{Step~2: the converse.}
Suppose $F$ sends every binary composite cocone to a pullback square in $\Spa$.
Because $u$ is fully faithful, $\eta_A$ is an equivalence for every $A\in\Atom_n$ (the dual of \cite[{Corollary~7.3.6.15, \href{https://kerodon.net/tag/030S}{Tag\nobreakspace 030S}}]{Lur18}).
We prove by induction on $0\leq k\leq n$ that $\eta_P$ is an equivalence for every $P\in\Mol_k$, regarded in $\underline{\Mol}_n$ via \lk{section*.428}{Lemma\nobreakspace 5.1.2\null \nobreakspace\textup{{\textup  {(i)}}\null }}.
For $k=0$, $\Mol_0\simeq\ast$ (\lk{lemma.3.1.18}{Lemma\nobreakspace 3.1.18\null }), so $P\simeq c_0\in\Atom_n$ and $\eta_P$ is an equivalence.
For $1\leq k\leq n$, assume that $\eta_S$ is an equivalence for every $0\leq j<k$ and every $S\in\Mol_j$, and let $\cW\hookrightarrow\Mol_k$ be the replete full subcategory spanned by those $P\in\Mol_k$ for which $\eta_P$ is an equivalence.
Then $\cW$ has the following properties:
\begin{enumerate}[label=\textup{(\alph*)}]
  \item for every $Q\in\Mol_{k-1}$, $\walkingid^*Q\in\cW$ by \lk{section*.278}{Theorem\nobreakspace 3.2.3\null \nobreakspace\textup{{\textup  {(iv)}}\null }} and the induction hypothesis;
  \item every $k$-atom lies in $\cW$;
  \item if $P,Q\in\cW$ are composable along $R\in\Mol_i$ with $0\leq i<k$, then $Q\circ_iP\in\cW$, since $F$ and $G$ both send the binary composite cocone to a pullback square and $\eta_P$, $\eta_Q$, and $\eta_R$ are equivalences.
\end{enumerate}
By inductive generation of $\Mol_k$ (\lk{theorem.3.3.7}{Theorem\nobreakspace 3.3.7\null }), $\cW=\Mol_k$.
Taking $k=n$ covers all of $\underline{\Mol}_n$ (\lk{definition.5.1.1}{Definition\nobreakspace 5.1.1\null }), so $\eta$ is an equivalence and $F\in\Seg(\underline{\Mol}_n)$.
\end{proof}

\begin{corollary}[Colimits of Segal presheaves on molecules]
\label{cor:nerve-segal-colimits}
Let $n\geq0$.
The inclusion $\Seg(\underline{\Mol}_n)\hookrightarrow\PSh(\underline{\Mol}_n)$ admits an accessible left adjoint; in particular, $\Seg(\underline{\Mol}_n)$ is cocomplete.
The Yoneda embedding factors as a fully faithful functor
\[
  \yo\colon\underline{\Mol}_n\hookrightarrow\Seg(\underline{\Mol}_n)
\]
and carries every binary composite cocone $Q\circ_iP=P\amalg_RQ$ to a pushout in $\Seg(\underline{\Mol}_n)$.
\end{corollary}
\begin{proof}[prf:nerve-segal-colimits]
Choose a small model of $\underline{\Mol}_n$ (\lk{section*.429}{Lemma\nobreakspace 5.1.2\null \nobreakspace\textup{{\textup  {(ii)}}\null }}).
The binary composite cocones give a small set of maps
\[
  \yo(P)\amalg_{\yo(R)}\yo(Q)\longrightarrow \yo(Q\circ_iP)
\]
in its presheaf category.
By \lk{theorem.5.1.9}{Theorem\nobreakspace 5.1.9\null }, their local objects are exactly $\Seg(\underline{\Mol}_n)$.
By \cite[{Theorem~9.5.7.1, \href{https://kerodon.net/tag/06VH}{Tag\nobreakspace 06VH}}]{Lur18}, $\Seg(\underline{\Mol}_n)$ is an accessible reflective localization of $\PSh(\underline{\Mol}_n)$, so the inclusion admits an accessible left adjoint and $\Seg(\underline{\Mol}_n)$ is cocomplete.
Representables are Segal by \lk{proposition.5.1.8}{Proposition\nobreakspace 5.1.8\null }, and Yoneda remains fully faithful in this full subcategory \cite[{Theorem~8.3.3.13, \href{https://kerodon.net/tag/03NJ}{Tag\nobreakspace 03NJ}}]{Lur18}.
The displayed maps become equivalences in the localization, which is the asserted pushout property.
\end{proof}

\begin{notation}[Algebraic patterns and Segal objects]
\label{not:nerve-pattern-notation}
Let $\cO$ be an algebraic pattern \cite[{Definition~2.1}]{CH21}, with inert--active factorization system $(\cO^{\mathrm{int}},\cO^{\mathrm{act}})$, full subcategory $\cO^{\mathrm{el}}\hookrightarrow\cO^{\mathrm{int}}$ of elementary objects, full elementary inclusion $i_{\cO}\colon\cO^{\mathrm{el}}\hookrightarrow\cO^{\mathrm{int}}$, and wide inert inclusion $j_{\cO}\colon\cO^{\mathrm{int}}\to\cO$.
For every $\cO$-complete $\infty$-category $\cC$, write $\Seg_{\cO}(\cC)\hookrightarrow\Fun(\cO,\cC)$ for the full subcategory of Segal $\cO$-objects \cite[{Definition~2.7}]{CH21}, and similarly $\Seg_{\cO^{\mathrm{int}}}(\cC)\hookrightarrow\Fun(\cO^{\mathrm{int}},\cC)$ for the inert subpattern $\cO^{\mathrm{int}}$.
Write $U_{\cO}\colon\Seg_{\cO}(\cC)\to\Fun(\cO^{\mathrm{el}},\cC)$ for restriction along $j_{\cO}\circ i_{\cO}$.
When $\cC$ is presentable, write $\Free_{\cO}$ for the left adjoint of $U_{\cO}$ and $T_{\cO}:=U_{\cO}\Free_{\cO}$ for the associated monad on $\Fun(\cO^{\mathrm{el}},\cC)$, called the \emph{free Segal space monad} of $\cO$ when $\cC=\Spa$ \cite[{Corollary~8.2}]{CH21}.
For each $O\in\cO$, write $\Act_{\cO}(O):=\bigl((\cO^{\mathrm{act}})_{/O}\bigr)^{\simeq}$ for the $\infty$-groupoid of active morphisms into $O$ in $\cO$ \cite[{Notation~8.3}]{CH21}.
\end{notation}

\begin{definition}[Extendable and slim patterns]
\label{def:nerve-pattern-terms}
Let $\cO$ be an algebraic pattern (\lk{notation.5.1.11}{Notation\nobreakspace 5.1.11\null }).
\begin{enumerate}[label=\textup{(\arabic*)}]
  \item\ilb{item:nerve-pattern-terms-extendable}
  The pattern $\cO$ is \emph{extendable} if left Kan extension $j_{\cO,!}\colon\Fun(\cO^{\mathrm{int}},\Spa)\to\Fun(\cO,\Spa)$ restricts to $\Seg_{\cO^{\mathrm{int}}}(\Spa)\to\Seg_{\cO}(\Spa)$ (equivalent to \cite[{Definition~8.5}]{CH21} by \cite[{Proposition~8.8}]{CH21}).
  \item\ilb{item:nerve-pattern-terms-slim}
  The pattern $\cO$ is \emph{slim} if every object $O\in\cO$ admits an active morphism $O\to E$ to some elementary object $E\in\cO^{\mathrm{el}}$ \cite[{Definition~14.7}]{CH21}.
\end{enumerate}
\end{definition}

\begin{definition}[Polynomial monads]
\label{def:nerve-polynomial-monad}
Let $\cI$ be a small $\infty$-category, and write $\Spa^{\cI}=\Fun(\cI,\Spa)\simeq\PSh(\cI^{\op})$.
A monad $T$ on $\Spa^{\cI}$ is \emph{polynomial} if its unit $\eta\colon\id\to T$ and multiplication $\mu\colon T^2\to T$ are cartesian natural transformations and its underlying endofunctor is a local right adjoint \cite[{Definition~10.4}]{CH21}.
\end{definition}

\begin{definition}[Saturated patterns]
\label{def:nerve-pattern-saturation}
Use the notation of \lk{notation.5.1.11}{Notation\nobreakspace 5.1.11\null } and \lk{definition.5.1.13}{Definition\nobreakspace 5.1.13\null }.
\begin{enumerate}[label=\textup{(\arabic*)}]
  \item\ilb{item:nerve-pattern-saturation-weber}
  For a polynomial monad $T$ on $\Spa^{\cI}$, its \emph{Weber pattern} is the algebraic pattern $\cW(T)$ whose opposite $\cW(T)^{\op}\hookrightarrow\Alg_T(\Spa^{\cI})$ is the full subcategory spanned by the free $T$-algebras on objects $X\in\Spa^{\cI}$ admitting a $T$-generic morphism $I\to TX$ from some representable $I\in\cI^{\op}$, equipped with the inert--active factorization system opposite to the Kleisli active--inert factorization system and with elementary objects the free $T$-algebras on representables \cite[{Definition~11.7, Corollary~12.21, and the opening of \S13}]{CH21}.
  The polynomial monad $T$ is \emph{complete} if the induced functor $\cI\to\cW(T)^{\mathrm{el}}$ is an equivalence \cite[{Definition~15.1}]{CH21}.
  \item\ilb{item:nerve-pattern-terms-saturation}
  For a slim extendable pattern $\cO$ (\lk{definition.5.1.12}{Definition\nobreakspace 5.1.12\null }) with free Segal space monad $T_{\cO}$ (\lk{proposition.A.6.4}{Proposition\nobreakspace A.6.4\null }), its \emph{saturation} is the Weber pattern $\overline{\cO}:=\cW(T_{\cO})$, equipped with the canonical morphism of algebraic patterns $\sigma_{\cO}\colon\cO\to\overline{\cO}$ \cite[{Remark~14.13}]{CH21}.
  \item\ilb{item:nerve-pattern-terms-saturated}
  A slim extendable pattern $\cO$ is \emph{saturated} if the Yoneda embedding $\cO^{\op}\to\Fun(\cO,\Spa)$ factors through $\Seg_{\cO}(\Spa)$, that is, $\Map_{\cO}(O,-)\in\Seg_{\cO}(\Spa)$ for every $O\in\cO$ \cite[{Definition~14.15}]{CH21}.
\end{enumerate}
\end{definition}

\begin{construction}[The molecular pattern]
\label{con:nerve-molecular-pattern}
Let $n\geq0$, and choose a small equivalent model of the essentially small $\infty$-category $\underline{\Mol}_n$ (\lk{section*.429}{Lemma\nobreakspace 5.1.2\null \nobreakspace\textup{{\textup  {(ii)}}\null }}).
The \emph{molecular pattern} is the algebraic pattern $\cO:=\underline{\Mol}_n^{\op}$ (\lk{notation.5.1.11}{Notation\nobreakspace 5.1.11\null }) equipped with the inert--active factorization system opposite to $(\Act,\Inert)$ (\lk{section*.430}{Lemma\nobreakspace 5.1.2\null \nobreakspace\textup{{\textup  {(iii)}}\null }}) and the full subcategory of elementary objects $\cO^{\mathrm{el}}:=\Atom_n^{\op}$ (\lk{section*.431}{Lemma\nobreakspace 5.1.2\null \nobreakspace\textup{{\textup  {(iv)}}\null }}).
\end{construction}

\begin{lemma}[The molecular pattern is slim, extendable, and saturated]
\label{lem:nerve-molecular-pattern-saturated}
Let $n\geq0$, and let $\cO=\underline{\Mol}_n^{\op}$ be the molecular pattern (\lk{construction.5.1.15}{Construction\nobreakspace 5.1.15\null }).
Then $\cO$ is slim, extendable, and saturated (\lk{definition.5.1.12}{Definition\nobreakspace 5.1.12\null }, \lk{definition.5.1.14}{Definition\nobreakspace 5.1.14\null }).
Moreover, under $\Fun(\cO^{\mathrm{el}},\Spa)=\PSh(\Atom_n)\simeq\Cpd_n$ (\lk{theorem.3.3.12}{Theorem\nobreakspace 3.3.12\null }) and $\Seg_{\cO}(\Spa)=\Seg(\underline{\Mol}_n)$ (\lk{definition.5.1.5}{Definition\nobreakspace 5.1.5\null }), for every $X\in\Cpd_n$ the action of $\Free$ on mapping spaces yields a natural transformation $\tau_X\colon i_{\cO,*}X\to j_{\cO}^*N_{\underline{\Mol}_n}(\Free X)$ in $\Fun(\cO^{\mathrm{int}},\Spa)$ whose transpose under $j_{\cO,!}\dashv j_{\cO}^*$ is an equivalence
\[
  \alpha_X\colon\Free_{\cO}X\simeq j_{\cO,!}i_{\cO,*}X\xrightarrow{\ \simeq\ }N_{\underline{\Mol}_n}(\Free X)
\]
in $\Seg(\underline{\Mol}_n)$, naturally in $X\in\Cpd_n$, with
\[
  (j_{\cO,!}i_{\cO,*}X)(P)\simeq\colim_{(P\actto Q)\in\Mol(P)^{\simeq}}X(Q)
  \qquad(P\in\underline{\Mol}_n).
\]
\end{lemma}
\begin{proof}[prf:nerve-molecular-pattern-saturated]
By \lk{construction.5.1.15}{Construction\nobreakspace 5.1.15\null }, $\Fun(\cO^{\mathrm{el}},\Spa)=\PSh(\Atom_n)\simeq\Cpd_n$ (\lk{theorem.3.3.12}{Theorem\nobreakspace 3.3.12\null }) and $\Seg_{\cO}(\Spa)=\Seg(\underline{\Mol}_n)$ (\lk{definition.5.1.5}{Definition\nobreakspace 5.1.5\null }).
Every $P\in\underline{\Mol}_n$ admits an active mark $c_n\actto P$ (\lk{definition.5.1.1}{Definition\nobreakspace 5.1.1\null }, \lk{definition.3.1.1}{Definition\nobreakspace 3.1.1\null }), which is an active morphism $P\actto c_n$ in $\cO$.
The globe $c_n$ is the atom on the profile $\id_{\partial c_n}$ for $n\geq1$, and $c_0=\At(\varnothing)$ (\lk{definition.3.3.1}{Definition\nobreakspace 3.3.1\null }), so $c_n\in\Atom_n^{\op}=\cO^{\mathrm{el}}$.
Hence $\cO$ is slim (\lk{section*.441}{Definition\nobreakspace 5.1.12\null \nobreakspace\textup{{\textup  {(2)}}\null }}).

Since $i_{\cO}\colon\Atom_n^{\op}\hookrightarrow(\underline{\Mol}_n)^{\Inert,\op}$ is $u^{\op}$, \lk{section*.434}{Lemma\nobreakspace 5.1.6\null \nobreakspace\textup{{\textup  {(i)}}\null }} yields
\[
  (i_{\cO,*}X)(P)\simeq\Map_{\Cpd_n}\bigl(\Gen(P),X\bigr)=X(P),
\]
naturally in $P\in\cO^{\mathrm{int}}=(\underline{\Mol}_n)^{\Inert,\op}$ and $X\in\Cpd_n$.
The action of $\Free$ on mapping spaces yields the natural transformation $\tau_X\colon i_{\cO,*}X\to j_{\cO}^*N_{\underline{\Mol}_n}(\Free X)$ in $\Fun(\cO^{\mathrm{int}},\Spa)$, transposing under $j_{\cO,!}\dashv j_{\cO}^*$ to $\alpha_X\colon j_{\cO,!}i_{\cO,*}X\to N_{\underline{\Mol}_n}(\Free X)$ in $\PSh(\underline{\Mol}_n)$.

Let $P\in\underline{\Mol}_n$.
Every active functor $P\actto Q$ in $\Free_n$ has $Q\in\underline{\Mol}_n$ (\lk{section*.428}{Lemma\nobreakspace 5.1.2\null \nobreakspace\textup{{\textup  {(i)}}\null }}).
Hence $\Act_{\cO}(P)\simeq\Mol(P)^{\simeq}$ (\lk{notation.5.1.11}{Notation\nobreakspace 5.1.11\null }, \lk{definition.3.1.1}{Definition\nobreakspace 3.1.1\null }).
By \lk{proposition.A.6.2}{Proposition\nobreakspace A.6.2\null },
\[
  (j_{\cO,!}i_{\cO,*}X)(P)\simeq\colim_{(P\actto Q)\in\Mol(P)^{\simeq}}X(Q),
\]
under which $\alpha_{X,P}$ sends $(a\colon P\actto Q,\,g\in X(Q))$ to $\Free(g)\circ a\in\Map(P,\Free X)$.
This is the equivalence of \lk{lemma.3.1.15}{Lemma\nobreakspace 3.1.15\null } and \lk{section*.269}{Proposition\nobreakspace 3.1.19\null \nobreakspace\textup{{\textup  {(i)}}\null }}, so $\alpha_X\colon j_{\cO,!}i_{\cO,*}X\xrightarrow{\simeq}N_{\underline{\Mol}_n}(\Free X)$ is an equivalence in $\PSh(\underline{\Mol}_n)$, naturally in $X\in\Cpd_n$.

Every object of $\Seg_{\cO^{\mathrm{int}}}(\Spa)$ is of the form $i_{\cO,*}X$ (\lk{proposition.A.6.1}{Proposition\nobreakspace A.6.1\null }), and $N_{\underline{\Mol}_n}(\Free X)\in\Seg(\underline{\Mol}_n)=\Seg_{\cO}(\Spa)$ (\lk{proposition.5.1.8}{Proposition\nobreakspace 5.1.8\null }).
Hence $\cO$ is extendable (\lk{section*.440}{Definition\nobreakspace 5.1.12\null \nobreakspace\textup{{\textup  {(1)}}\null }}), and $\Free_{\cO}\simeq j_{\cO,!}i_{\cO,*}$ (\lk{proposition.A.6.3}{Proposition\nobreakspace A.6.3\null }).
Because $\yo(P)\in\Seg(\underline{\Mol}_n)$ for every $P\in\underline{\Mol}_n$ (\lk{proposition.5.1.8}{Proposition\nobreakspace 5.1.8\null }), $\cO$ is also saturated (\lk{section*.444}{Definition\nobreakspace 5.1.14\null \nobreakspace\textup{{\textup  {(3)}}\null }}).
\end{proof}

\begin{notation}[The $\Tmon{n}$-algebra comparison functor]
\label{not:nerve-comparison-functor}
Let $n\geq0$, with $\Free\dashv U_n\colon\Cpd_n\rightleftarrows\Catn{n}$ (\lk{proposition.2.7.2}{Proposition\nobreakspace 2.7.2\null }) and free-category monad $\Tmon{n}=U_n\Free$ (\lk{notation.2.7.5}{Notation\nobreakspace 2.7.5\null }).
Write $\Free_{\Tmon{n}}\dashv U_{\Tmon{n}}\colon\Cpd_n\rightleftarrows\Alg_{\Tmon{n}}(\Cpd_n)$ for the free--forgetful adjunction of $\Tmon{n}$.
Write
\[
  \kappa_n\colon\Catn{n}\longrightarrow\Alg_{\Tmon{n}}(\Cpd_n)
\]
for the comparison functor over $\Cpd_n$ induced by the left $\Tmon{n}$-module structure on $U_n$ (\lk{proposition.A.7.2}{Proposition\nobreakspace A.7.2\null }).
\end{notation}

\begin{proposition}[Segal presheaves on molecules are $\Tmon{n}$-algebras]
\label{prop:nerve-segal-algebras}
Let $n\geq0$, let $\cO=\underline{\Mol}_n^{\op}$ be the molecular pattern (\lk{construction.5.1.15}{Construction\nobreakspace 5.1.15\null }), and let $\kappa_n\colon\Catn{n}\to\Alg_{\Tmon{n}}(\Cpd_n)$ be the comparison functor (\lk{notation.5.1.17}{Notation\nobreakspace 5.1.17\null }).
\begin{enumerate}[label=\textup{(\roman*)}]
  \item\ilb{item:nerve-segal-algebras-monad}
  The restriction $U_{\cO}\colon\Seg(\underline{\Mol}_n)\to\Cpd_n$ is monadic with monad $T_{\cO}\simeq\Tmon{n}$, and for every $X\in\Cpd_n$ and every $A\in\underline{\Mol}_n$ with $\Gen(A)\in\Atom_n$,
  \[
    (\Tmon{n}X)(A)\simeq\colim_{(A\actto P)\in\Mol(A)^{\simeq}}X(P).
  \]
  \item\ilb{item:nerve-segal-algebras-equivalence}
  The induced functor $\Phi_{\cO}\colon\Seg(\underline{\Mol}_n)\xrightarrow{\simeq}\Alg_{\Tmon{n}}(\Cpd_n)$ is an equivalence over $\Cpd_n$ satisfying $\Phi_{\cO}\circ N_{\underline{\Mol}_n}\simeq\kappa_n$.
\end{enumerate}
\end{proposition}
\begin{proof}[prf:nerve-segal-algebras]
By \lk{proposition.A.6.1}{Proposition\nobreakspace A.6.1\null } and \lk{lemma.5.1.16}{Lemma\nobreakspace 5.1.16\null }, $\Free_{\cO}\dashv U_{\cO}\colon\Cpd_n\rightleftarrows\Seg(\underline{\Mol}_n)$ is monadic with $\Free_{\cO}\simeq j_{\cO,!}i_{\cO,*}$ and counit $\varepsilon_{\cO}$, inducing an equivalence $\Phi_{\cO}\colon\Seg(\underline{\Mol}_n)\xrightarrow{\simeq}\Alg_{T_{\cO}}(\Cpd_n)$ over $\Cpd_n$.
In particular, $U_{\cO}$ lifts to a left $T_{\cO}$-module $\overline U_{\cO}$ with action $U_{\cO}\varepsilon_{\cO}$ (\lk{proposition.A.7.2}{Proposition\nobreakspace A.7.2\null }).
Since $U_{\cO}\circ N_{\underline{\Mol}_n}\simeq U_n$ (\lk{proposition.3.3.24}{Proposition\nobreakspace 3.3.24\null }), precomposing $\overline U_{\cO}$ with $N_{\underline{\Mol}_n}$ lifts $U_n$ to a left $T_{\cO}$-module $\overline U_n$ with action $U_{\cO}\varepsilon_{\cO}N_{\underline{\Mol}_n}$, yielding the commutative diagram
\[
  \dg{65}{234.91525pt}{30.7317pt}{26.54163pt}
\]
Let $\tau_X$ and $\alpha_X\colon\Free_{\cO}X\xrightarrow{\simeq}N_{\underline{\Mol}_n}(\Free X)$ be the natural transformations of \lk{lemma.5.1.16}{Lemma\nobreakspace 5.1.16\null }.
Restricting $\tau_X$ to $A\in\underline{\Mol}_n$ with $\Gen(A)\in\Atom_n$ gives $\Free\colon X(A)\to\Map(A,\Free X)$, which is the unit $\eta_X\colon X\to U_n\Free X\simeq U_{\cO}N_{\underline{\Mol}_n}(\Free X)$ (\lk{proposition.3.3.24}{Proposition\nobreakspace 3.3.24\null }).
The adjunction $\Free_{\cO}\dashv U_{\cO}$ is the composite of the equivalence $i_{\cO,*}\colon\Fun(\cO^{\mathrm{el}},\Spa)\xrightarrow{\simeq}\Seg_{\cO^{\mathrm{int}}}(\Spa)$ and $j_{\cO,!}\dashv j_{\cO}^*$ restricted to the Segal subcategories.
Thus $\alpha\colon\Free_{\cO}\xrightarrow{\simeq}N_{\underline{\Mol}_n}\Free$ is the adjoint mate $(\varepsilon_{\cO}N_{\underline{\Mol}_n}\Free)\circ(\Free_{\cO}\eta)$ of $\eta$.
Hence the composite
\[
  T_{\cO}\xrightarrow{\ T_{\cO}\eta\ }T_{\cO}U_n\Free\xrightarrow{\ U_{\cO}\varepsilon_{\cO}N_{\underline{\Mol}_n}\Free\ }U_n\Free
\]
is $U_{\cO}(\alpha)$, which is an equivalence.

By \lk{proposition.A.7.2}{Proposition\nobreakspace A.7.2\null }, $\overline U_n$ exhibits $T_{\cO}$ as the endomorphism monad $\Tmon{n}$ of $U_n$.
Hence $T_{\cO}\simeq\Tmon{n}$ on $\Cpd_n$ and $\Phi_{\cO}\circ N_{\underline{\Mol}_n}\simeq\kappa_n\colon\Catn{n}\to\Alg_{\Tmon{n}}(\Cpd_n)$, proving \lk{section*.447}{\textup{{\textup  {(ii)}}\null }}.
Evaluating $\alpha_X$ at $A\in\underline{\Mol}_n$ with $\Gen(A)\in\Atom_n$ via \lk{lemma.5.1.16}{Lemma\nobreakspace 5.1.16\null } gives
\[
  (\Tmon{n}X)(A)\simeq\colim_{(A\actto P)\in\Mol(A)^{\simeq}}X(P),
\]
proving \lk{section*.446}{\textup{{\textup  {(i)}}\null }}.
\end{proof}

\begin{proposition}[$\Tmon{n}$ is a complete polynomial monad]
\label{prop:nerve-polynomial-comonadic}
Let $n\geq0$, and let $\cO=\underline{\Mol}_n^{\op}$ be the molecular pattern (\lk{construction.5.1.15}{Construction\nobreakspace 5.1.15\null }).
Then the free-category monad $\Tmon{n}$ on $\Cpd_n$ (\lk{notation.2.7.5}{Notation\nobreakspace 2.7.5\null }) is a complete polynomial monad (\lk{definition.5.1.13}{Definition\nobreakspace 5.1.13\null }, \lk{definition.5.1.14}{Definition\nobreakspace 5.1.14\null }), and the saturation morphism
\[
  \sigma_{\cO}\colon\underline{\Mol}_n^{\op}\xrightarrow{\ \simeq\ }\cW(\Tmon{n})
\]
is an equivalence of algebraic patterns.
\end{proposition}
\begin{proof}[prf:nerve-polynomial-comonadic]
By \lk{lemma.5.1.16}{Lemma\nobreakspace 5.1.16\null }, $\cO=\underline{\Mol}_n^{\op}$ is slim, extendable, and saturated, and by \lk{section*.446}{Proposition\nobreakspace 5.1.18\null \nobreakspace\textup{{\textup  {(i)}}\null }}, $\Tmon{n}\simeq T_{\cO}$.
Hence $\Tmon{n}$ is polynomial by \lk{proposition.A.6.4}{Proposition\nobreakspace A.6.4\null } and complete by \lk{proposition.A.6.5}{Proposition\nobreakspace A.6.5\null }, and $\sigma_{\cO}\colon\underline{\Mol}_n^{\op}\xrightarrow{\simeq}\cW(\Tmon{n})$ is an equivalence of algebraic patterns by \lk{proposition.A.6.7}{Proposition\nobreakspace A.6.7\null }.
\end{proof}

\section{The collar theorem}\label{sec:nerve-collar}

Let $1\leq k\leq n$ and $B\in\partial\Mol_k$.
By \lk{theorem.5.2.12}{Theorem\nobreakspace 5.2.12\null }, the atomic cocone map $q_B\colon\operatorname{Corep}_k(B)\to \yo(\At B)$ is an equivalence in $\Seg(\underline{\Mol}_n)$.
In $\Seg(\underline{\Mol}_n)$, $\yo(\At B)$ is thus obtained by attaching one $k$-globe to the faces of $B$ along its boundary.
Every $F\in\Seg(\underline{\Mol}_n)$ carries this atomic cocone to a limit in $\Spa$.
The proof of \lk{theorem.5.2.12}{Theorem\nobreakspace 5.2.12\null } builds the collar $\Col_\bullet(B)$ (\lk{definition.5.2.9}{Definition\nobreakspace 5.2.9\null }) and a retraction $\tilde t_\bullet(B)$ of its cocone map $e_\bullet(B)$ (\lk{lemma.5.2.10}{Lemma\nobreakspace 5.2.10\null }).
The inverse of $q_B$ is $\tilde t_k(B)\circ \yo(h_B)$, where $h_B\colon\At(B)\to\Col(B)$ is adjoint to $\phi_B^{-1}$ under $\At\dashv\partial$.

\begin{notation}[The globular index and inert face inclusions]
\label{not:nerve-globular-index}
Fix $n\geq0$.
For $1\leq m\leq n$, let $\mathbb G_{\geq m}$ be the full subcategory of $(\underline{\Mol}_n)^{\Inert}$ spanned by $c_m,\ldots,c_n$, and write
\[
  c_\bullet\colon\mathbb G_{\geq m}\longrightarrow\underline{\Mol}_n
\]
for the inclusion.
Use $\Face_m$ and $\Face_m^\pm$ for the face posets of \lk{notation.1.1.26}{Notation\nobreakspace 1.1.26\null }, $c\colon\Face_{n+1}\to\underline{\Mol}_n$ for their diagram of globes $(i,\epsilon)\mapsto c_i$, and $\sigma_j^\epsilon$ for the globular inclusions of \lk{notation.1.1.10}{Notation\nobreakspace 1.1.10\null }.
For $0\leq m\leq n$, $S\in\Mol_m$, and $(j,\epsilon)\in\Face_m$, write $f_j^\epsilon(S)\colon\partial_j^\epsilon S\inertto S$ for the inert face inclusion (\lk{definition.3.1.10}{Definition\nobreakspace 3.1.10\null }, \lk{lemma.3.1.5}{Lemma\nobreakspace 3.1.5\null }).
For $1\leq r\leq m$, write $f_{<r}(S)$ for the resulting inert face cocone $\Face_r\to(\underline{\Mol}_n)^{\Inert}_{/S}$ obtained from $\Face_r\to(\Free_n)_{/c_m}$ (\lk{lemma.3.1.8}{Lemma\nobreakspace 3.1.8\null }), abbreviating $f(S):=f_{<m}(S)$ when $r=m$.
\end{notation}

\begin{lemma}[Identification of the globular index]
\label{lem:nerve-globular-index}
For every $n\geq0$ and $1\leq m\leq n$, the category $\mathbb G_{\geq m}$ of \lk{notation.5.2.1}{Notation\nobreakspace 5.2.1\null } is equivalent to the ordinary category with objects $c_m,\ldots,c_n$ whose morphisms $c_j\to c_k$ are $\sigma_j^-,\sigma_j^+$ for $j<k$, $\id_{c_j}$ for $j=k$, and none for $j>k$, subject to the relations of \lk{section*.63}{Proposition\nobreakspace 1.1.28\null \nobreakspace\textup{{\textup  {(iii)}}\null }\nobreakspace\textup{{\textup  {(a)}}\null }}.
\end{lemma}
\begin{proof}[prf:nerve-globular-index]
The embedding of \lk{section*.50}{Proposition\nobreakspace 1.1.21\null \nobreakspace\textup{{\textup  {(i)}}\null }} makes the mapping spaces between globes discrete.
An inert map preserves computad generators (\lk{theorem.2.6.2}{Theorem\nobreakspace 2.6.2\null }), so between these strict globes the only possible inert maps $c_j\to c_k$ are the two signed face maps for $j<k$, the identity for $j=k$, and none for $j>k$.
Conversely, the signed face maps lift to computad maps by \lk{lemma.2.1.9}{Lemma\nobreakspace 2.1.9\null }, hence are inert by \lk{theorem.2.6.2}{Theorem\nobreakspace 2.6.2\null }.
Their relations are those of \lk{section*.63}{Proposition\nobreakspace 1.1.28\null \nobreakspace\textup{{\textup  {(iii)}}\null }\nobreakspace\textup{{\textup  {(a)}}\null }}, identifying $\mathbb G_{\geq m}$ with the stated ordinary category.
\end{proof}

\begin{construction}[Corepresenting objects of profiles]
\label{con:nerve-corep-cocone}
Fix $n\geq0$ and use \lk{notation.5.2.1}{Notation\nobreakspace 5.2.1\null } and \lk{lemma.5.2.2}{Lemma\nobreakspace 5.2.2\null }.
All colimits below are taken in $\Seg(\underline{\Mol}_n)$ or its indicated functor category (\lk{corollary.5.1.10}{Corollary\nobreakspace 5.1.10\null }).
\begin{enumerate}[label=\textup{(\arabic*)}]
  \item\ilb{item:nerve-corep-cocone-corepresenting}
  For $1\leq m\leq n$ and $B\in\partial\Mol_m$, applying \lk{lemma.3.1.8}{Lemma\nobreakspace 3.1.8\null } to $\Face_m\to(\Free_n)_{/\partial c_m}$ (\lk{notation.1.1.26}{Notation\nobreakspace 1.1.26\null }) yields the inert face diagram
  \[
    B_\bullet\colon\Face_m\longrightarrow(\underline{\Mol}_n)^{\Inert},
    \qquad (j,\epsilon)\longmapsto B_j^\epsilon,
  \]
  and the active marking $\mu_B\colon c|_{\Face_m}\Longrightarrow B_\bullet$ in $\Fun(\Face_m,\underline{\Mol}_n)$ (\lk{section*.276}{Theorem\nobreakspace 3.2.3\null \nobreakspace\textup{{\textup  {(ii)}}\null }}, \lk{section*.428}{Lemma\nobreakspace 5.1.2\null \nobreakspace\textup{{\textup  {(i)}}\null }}).
  Write
  \[
    \yo(\partial c_m):=\colim_{(j,\epsilon)\in\Face_m}\yo(c_j),
    \qquad \yo(B):=\colim_{(j,\epsilon)\in\Face_m}\yo(B_j^\epsilon).
  \]
  The \emph{corepresenting object} of $B$ is the pushout
  \[
    \operatorname{Corep}_\bullet(B):=\yo(c_\bullet)\mathop{\amalg}_{\const(\yo(\partial c_m))}\const\bigl(\yo(B)\bigr)
    \quad\text{in }\Fun\bigl(\mathbb G_{\geq m},\Seg(\underline{\Mol}_n)\bigr),
  \]
  formed along the globular-face transformation $\sigma\colon\const(\yo(\partial c_m))\to \yo(c_\bullet)$ and the transformation induced by $\mu_B$.
  To specify the dependence on $B$, take this pushout of the restriction diagrams in $\Fun(\partial\Mol_m\times\mathbb G_{\geq m},\Seg(\underline{\Mol}_n))$ before evaluation at $B$.
  Write $\operatorname{Corep}_k(B):=\operatorname{Corep}_\bullet(B)(c_k)$ for $m\leq k\leq n$.

  \item\ilb{item:nerve-corep-cocone-maps}
  For $1\leq r\leq k\leq n$ and $S\in\Mol_k$, put
  \[
    \partial_{<r}S:=(\partial c_r\to c_k)^!S\in\partial\Mol_r
  \]
  (\lk{lemma.3.1.3}{Lemma\nobreakspace 3.1.3\null }).
  Apply \lk{lemma.3.1.8}{Lemma\nobreakspace 3.1.8\null } to $\Face_r\to(\Free_n)_{/c_k}$.
  Define the \emph{cocone map}
  \[
    e_S\colon\operatorname{Corep}_k(\partial_{<r}S)\longrightarrow \yo(S)
  \]
  by the resulting cocone: its restriction to $\yo(c_k)$ is the active mark of $S$, and its restriction to $\yo(\partial_{<r}S)$ is the colimit of the inert face inclusions.
  Suppress $r$ from $e_S$ when it is specified by $\partial_{<r}S$.

  \item\ilb{item:nerve-corep-cocone-endpoint-maps}
  For $2\leq m\leq n$ and $B'\in\partial\Mol_{m-1}$, define the \emph{endpoint maps}
  \[
    u^-,u^+\colon\const\bigl(\operatorname{Corep}_{m-1}(B')\bigr)
    \rightrightarrows\operatorname{Corep}_\bullet(B')|_{\mathbb G_{\geq m}}
  \]
  as the transformations induced by $\sigma_{m-1}^-,\sigma_{m-1}^+\colon\const(c_{m-1})\rightrightarrows c_\bullet|_{\mathbb G_{\geq m}}$.

  \item\ilb{item:nerve-corep-cocone-atomic-map}
  Let $1\leq m\leq n$ and let $B\in\partial\Mol_m$.
  Let $\eta_B\colon B\xrightarrow{\simeq}\partial\At(B)$ be the unit of \lk{theorem.3.3.3}{Theorem\nobreakspace 3.3.3\null }.
  Define the \emph{atomic cocone map} by
  \[
    q_B:=e_{\At(B)}\circ\operatorname{Corep}_m(\eta_B)\colon\operatorname{Corep}_m(B)\longrightarrow \yo(\At B).
  \]
\end{enumerate}
\end{construction}

\begin{lemma}[Universal property and functoriality of corepresenting objects]
\label{lem:nerve-corep-cocone-properties}
Let $n\geq0$ and use the construction of \lk{construction.5.2.3}{Construction\nobreakspace 5.2.3\null }.
\begin{enumerate}[label=\textup{(\roman*)}]
  \item\ilb{item:nerve-corep-cocone-properties-mapping-spaces-corepresenting-cocones}
  For $1\leq m\leq k\leq n$, $B\in\partial\Mol_m$, and $F\in\Seg(\underline{\Mol}_n)$, set
  \[
    R_{B,k}(F):=F(c_k)\mathop{\times}_{\lim_{\Face_m^{\op}}F(c_j)}\lim_{\Face_m^{\op}}F(B_j^\epsilon),
    \qquad R_B(F):=R_{B,m}(F).
  \]
  Restriction to the defining cocone induces an equivalence
  \[
    \Map_{\Seg(\underline{\Mol}_n)}\bigl(\operatorname{Corep}_k(B),F\bigr)
    \xrightarrow{\ \simeq\ }R_{B,k}(F),
  \]
  natural in $B$, $c_k\in\mathbb G_{\geq m}$, and $F$.
  \item\ilb{item:nerve-corep-cocone-properties-functoriality-corepresenting-comparison}
  For $1\leq r\leq k\leq n$, the cocone maps define a functor
  \[
    \Mol_k\longrightarrow\Fun\bigl([1],\Seg(\underline{\Mol}_n)\bigr),
    \qquad S\longmapsto\bigl(e_S\colon\operatorname{Corep}_k(\partial_{<r}S)\to \yo(S)\bigr).
  \]
  For $2\leq m\leq n$ and $S\in\Mol_m$, the following squares commute, naturally in $S$:
  \[
    \dg{66}{240.63643pt}{41.58266pt}{35.94206pt}
  \]
\end{enumerate}
\end{lemma}
\begin{proof}[prf:nerve-corep-cocone-properties]
\emph{Assertion~\lk{section*.455}{\textup{{\textup  {(i)}}\null }}.}
Colimits in the functor category are pointwise \cite[{Proposition~7.1.8.2, \href{https://kerodon.net/tag/05QG}{Tag\nobreakspace 05QG}}]{Lur18}.
Mapping the defining pushout of $\operatorname{Corep}_k(B)$ into $F$ gives the pullback of $\Map(\yo(c_k),F)$ and $\Map(\yo(B),F)$ over $\Map(\yo(\partial c_m),F)$.
Yoneda and the two defining colimits identify these three spaces with the three entries in $R_{B,k}(F)$.
This construction takes place in the functor categories of $B$, $c_k$, and $F$, so the equivalence is natural in all three variables.

\emph{Assertion~\lk{section*.456}{\textup{{\textup  {(ii)}}\null }}.}
The restriction diagrams and their active markings are functorial in $S$ by \lk{lemma.3.1.8}{Lemma\nobreakspace 3.1.8\null }.
Taking their $\Face_r$-colimits and the defining pushouts gives the asserted arrow-valued functor.
For the face squares, apply the same restriction lemma to
\[
  \Face_m^\pm=\Face_{m-1}\cup\{(m-1,\pm)\}\longrightarrow(\Free_n)_{/c_m}.
\]
The terminal object $(m-1,\pm)$ identifies $\partial_{<m-1}S$ with $\partial(\partial_{m-1}^\pm S)$ in $\partial\Mol_{m-1}$.
The two inclusions of this face diagram into the diagram over $S$ induce the two displayed squares on taking colimits and pushouts.
They arise from natural transformations of the restriction diagrams, which supplies their naturality in $S$ and their common lower-face coherences.
\end{proof}

\begin{construction}[The collar pushout diagrams]
\label{con:nerve-collar-diagrams}
Let $n\geq0$, let $2\leq m\leq n$, and let
\[
  B=(P,Q,\tau)\in\partial\Mol_m
  \simeq\Mol_{m-1}\times_{\partial\Mol_{m-1}}\Mol_{m-1}
\]
(\lk{section*.276}{Theorem\nobreakspace 3.2.3\null \nobreakspace\textup{{\textup  {(ii)}}\null }}).
Put $B':=\partial P$, with $\tau\colon B'\xrightarrow{\simeq}\partial Q$, and $T:=\At(B')$.
Use the corepresenting objects of \lk{construction.5.2.3}{Construction\nobreakspace 5.2.3\null } and the globular index of \lk{notation.5.2.1}{Notation\nobreakspace 5.2.1\null } and \lk{lemma.5.2.2}{Lemma\nobreakspace 5.2.2\null }.
\begin{enumerate}[label=\textup{(\arabic*)}]
  \item\ilb{item:nerve-collar-diagrams-boundary-cocones}
  Let $\varepsilon_P\colon T\to P$ be the counit of $\At\dashv\partial$ at $P$, and let $\varepsilon_Q$ be the composite $T\xrightarrow{\At\tau}\At(\partial Q)\to Q$ of $\At\tau$ with the counit at $Q$ (\lk{theorem.3.3.3}{Theorem\nobreakspace 3.3.3\null }).
  Put
  \[
    v^-:=e_P\colon\operatorname{Corep}_{m-1}(B')\to \yo(P),
    \qquad
    v^+:=e_Q\circ\operatorname{Corep}_{m-1}(\tau)\colon\operatorname{Corep}_{m-1}(B')\to \yo(Q).
  \]
  Let $\ell_P\colon\const(\yo(P))\to\operatorname{Corep}_\bullet(B)$ and $\ell_Q\colon\const(\yo(Q))\to\operatorname{Corep}_\bullet(B)$ be the composites through $\const(\yo(B))$.
  Define
  \[
    \ell_{\mathrm{mid}}\colon\operatorname{Corep}_\bullet(B')|_{\mathbb G_{\geq m}}\longrightarrow\operatorname{Corep}_\bullet(B)
  \]
  from the identity on $\yo(c_\bullet)$ and the map $\yo(B')\to \yo(B)$ induced by the common lower face diagram.
  Let $h^-$ and $h^+$ be the restrictions of the pushout cocone of $\operatorname{Corep}_\bullet(B)$ to the face subdiagrams $\Face_m^-$ and $\Face_m^+$ of $\Face_m$:
  \[
    h^-\colon\ell_P\circ\const(v^-)\simeq\ell_{\mathrm{mid}}\circ u^-,
    \qquad
    h^+\colon\ell_Q\circ\const(v^+)\simeq\ell_{\mathrm{mid}}\circ u^+.
  \]

  \item\ilb{item:nerve-collar-diagrams-triple-globe-diagram}
  In $\Fun(\mathbb G_{\geq m},\Theta_n)$, set
  \[
    \Gamma_\bullet:=c_\bullet\amalg_{\const(c_{m-1})}c_\bullet
        \amalg_{\const(c_{m-1})}c_\bullet,
  \]
  with each gluing formed along the target of the preceding copy and the source of the following copy.
  Write $\mathrm{in}_1,\mathrm{in}_2,\mathrm{in}_3$ for the three leaf inclusions and $\nabla_\bullet\colon c_\bullet\to\Gamma_\bullet$ for their walking composite (\lk{notation.1.1.10}{Notation\nobreakspace 1.1.10\null }).
  Define $\pi_\bullet\colon\Gamma_\bullet\to c_\bullet$ by
  \[
    \pi_\bullet\mathrm{in}_1=\sigma_{m-1}^-\walkingid^{\bullet-(m-1)},
    \qquad \pi_\bullet\mathrm{in}_2=\id,
    \qquad \pi_\bullet\mathrm{in}_3=\sigma_{m-1}^+\walkingid^{\bullet-(m-1)}.
  \]
  The globular relations used in these diagrams are those of \lk{section*.62}{Proposition\nobreakspace 1.1.28\null \nobreakspace\textup{{\textup  {(iii)}}\null }}.

  \item\ilb{item:nerve-collar-diagrams-pushed-out-maps}
  Regard $\Gamma_\bullet$ as a diagram in $\underline{\Mol}_n$ by \lk{notation.5.3.17}{Notation\nobreakspace 5.3.17\null }.
  In $\Fun(\mathbb G_{\geq m},\Seg(\underline{\Mol}_n))$, put
  \[
    \widetilde\Gamma_\bullet
      :=\yo(\Gamma_\bullet)\amalg_{\const(\yo(\partial c_{m-1}))}\const\bigl(\yo(B')\bigr),
  \]
  where $\const(\yo(\partial c_{m-1}))\to\yo(\Gamma_\bullet)$ is the common restriction of $\yo(\mathrm{in}_1)$, $\yo(\mathrm{in}_2)$ and $\yo(\mathrm{in}_3)$ to the faces of dimension less than $m-1$ (\lk{section*.63}{Proposition\nobreakspace 1.1.28\null \nobreakspace\textup{{\textup  {(iii)}}\null }\nobreakspace\textup{{\textup  {(a)}}\null }}).
  Pushing out the maps of \lk{section*.459}{\textup{{\textup  {(2)}}\null }} along $\const(\yo(\partial c_{m-1}))\to\const(\yo(B'))$ defines
  \[
    \operatorname{Corep}_\bullet(B')|_{\mathbb G_{\geq m}}
    \xrightarrow{\widetilde\nabla}\widetilde\Gamma_\bullet
    \xrightarrow{\widetilde\pi}\operatorname{Corep}_\bullet(B')|_{\mathbb G_{\geq m}},
  \]
  and leaf maps $\mathrm{in}_a\colon\operatorname{Corep}_\bullet(B')|_{\mathbb G_{\geq m}}\to\widetilde\Gamma_\bullet$ for $a\in\{1,2,3\}$.
  For $r\in\{m-1,m\}$, write
  \[
    \widehat{\walkingid}_r\colon\operatorname{Corep}_\bullet(B')|_{\mathbb G_{\geq m}}
        \longrightarrow\const\bigl(\operatorname{Corep}_r(B')\bigr)
  \]
  for the map pushed out from $\walkingid^{\bullet-r}\colon c_\bullet\to\const(c_r)$.
\end{enumerate}
\end{construction}

\begin{lemma}[Corepresenting objects are double pushouts]
\label{lem:nerve-collar-faces}
Let $n\geq0$, let $2\leq m\leq n$, and let $B\in\partial\Mol_m$.
Use the objects and maps of \lk{construction.5.2.5}{Construction\nobreakspace 5.2.5\null }.
\begin{enumerate}[label=\textup{(\roman*)}]
  \item\ilb{item:nerve-collar-faces-boundary-maps}
  The maps $v^-$ and $v^+$ satisfy
  \[
    v^-\simeq \yo(\varepsilon_P)\circ q_{B'},\qquad
    v^+\simeq \yo(\varepsilon_Q)\circ q_{B'}.
  \]
  \item\ilb{item:nerve-collar-faces-boundary-face-comparison-collars}
  The cocone with legs $\ell_P,\ell_{\mathrm{mid}},\ell_Q$ and homotopies $h^-,h^+$ induces an equivalence
  \begin{equations*}[rL]
    &\const\bigl(\yo(P)\bigr)\mathop{\amalg}_{\const(\operatorname{Corep}_{m-1}(B'))}
      \bigl(\operatorname{Corep}_\bullet(B')|_{\mathbb G_{\geq m}}\bigr)
      \mathop{\amalg}_{\const(\operatorname{Corep}_{m-1}(B'))}\const\bigl(\yo(Q)\bigr)\\
    &\hspace{5em}\xrightarrow{\ \simeq\ }\operatorname{Corep}_\bullet(B)
  \end{equations*}
  in $\Fun(\mathbb G_{\geq m},\Seg(\underline{\Mol}_n))$, with gluings $(v^-,u^-)$ and $(u^+,v^+)$.
\end{enumerate}
\end{lemma}
\begin{proof}[prf:nerve-collar-faces]
\emph{Assertion~\lk{section*.461}{\textup{{\textup  {(i)}}\null }}.}
By the triangle identity for $\At\dashv\partial$ (\lk{theorem.3.3.3}{Theorem\nobreakspace 3.3.3\null }), $\partial\varepsilon_P\circ\eta_{B'}\simeq\id_{B'}$ and $\partial\varepsilon_Q\circ\eta_{B'}\simeq\tau$ in $\partial\Mol_{m-1}$.
Cocone functoriality (\lk{section*.456}{Lemma\nobreakspace 5.2.4\null \nobreakspace\textup{{\textup  {(ii)}}\null }}) along $\varepsilon_P$ and $\varepsilon_Q$ therefore gives $\yo(\varepsilon_P)\circ q_{B'}\simeq e_P=v^-$ and $\yo(\varepsilon_Q)\circ q_{B'}\simeq e_Q\circ\operatorname{Corep}_{m-1}(\tau)=v^+$.

\emph{Assertion~\lk{section*.462}{\textup{{\textup  {(ii)}}\null }}.}
The elements $(m-1,-)$ and $(m-1,+)$ are incomparable in $\Face_m=\Face_m^-\cup_{\Face_{m-1}}\Face_m^+$ and terminal in $\Face_m^-$ and $\Face_m^+$ respectively (\lk{notation.1.1.26}{Notation\nobreakspace 1.1.26\null }); when $m=2$, the intersection $\Face_m^-\cap\Face_m^+$ is $\Face_1=\{(0,-),(0,+)\}$.
Hence $\mathrm{N}(\Face_m)\cong\mathrm{N}(\Face_m^-)\amalg_{\mathrm{N}(\Face_{m-1})}\mathrm{N}(\Face_m^+)$.
By \lk{proposition.A.1.7}{Proposition\nobreakspace A.1.7\null }, \lk{section*.3052}{Proposition\nobreakspace A.1.3\null \nobreakspace\textup{{\textup  {(i)}}\null }}, and \cite[{dual of Corollary~7.2.2.3, \href{https://kerodon.net/tag/02XR}{Tag\nobreakspace 02XR}}]{Lur18}, the defining colimits of \lk{section*.451}{Construction\nobreakspace 5.2.3\null \nobreakspace\textup{{\textup  {(1)}}\null }} in $\Seg(\underline{\Mol}_n)$ yield the pushouts
\[
  \yo(\partial c_m)\simeq \yo(c_{m-1})\mathop{\amalg}_{\yo(\partial c_{m-1})}\yo(c_{m-1}),
  \qquad
  \yo(B)\simeq \yo(P)\mathop{\amalg}_{\yo(B')}\yo(Q).
\]
Write $\bar\mu_{B'}\colon \yo(\partial c_{m-1})\to \yo(B')$ and $\bar\mu_B\colon \yo(\partial c_m)\to \yo(B)$ for the colimit maps induced by $\mu_{B'}$ and $\mu_B$ (\lk{section*.451}{Construction\nobreakspace 5.2.3\null \nobreakspace\textup{{\textup  {(1)}}\null }}).
By pushout pasting \cite[{Proposition~7.6.2.40, \href{https://kerodon.net/tag/03FZ}{Tag\nobreakspace 03FZ}}]{Lur18}, pushing out $\yo(\partial c_m)$ along $\bar\mu_{B'}$ yields the equivalence
\[
  \yo(\partial c_m)\mathop{\amalg}_{\yo(\partial c_{m-1})}\yo(B')
  \simeq\operatorname{Corep}_{m-1}(B')\mathop{\amalg}_{\yo(B')}\operatorname{Corep}_{m-1}(B').
\]
In $\Fun(\mathbb{G}_{\geq m},\Seg(\underline{\Mol}_n))$, form the vertical diagram
\[
  \dg{67}{327.4721pt}{47.66473pt}{49.05273pt}
\]
Pasting the pushout defining $\yo(\partial c_m)\amalg_{\yo(\partial c_{m-1})}\yo(B')$ on the left of the top square produces the defining pushout of $\operatorname{Corep}_\bullet(B')|_{\mathbb{G}_{\geq m}}$, so the top square is a pushout \cite[{Proposition~7.6.2.40, \href{https://kerodon.net/tag/03FZ}{Tag\nobreakspace 03FZ}}]{Lur18}.
The left vertical composite is $\const(\bar\mu_B)$, so the outer rectangle is the defining pushout of $\operatorname{Corep}_\bullet(B)$ (\lk{section*.451}{Construction\nobreakspace 5.2.3\null \nobreakspace\textup{{\textup  {(1)}}\null }}).
Hence the bottom square is a pushout \cite[{Proposition~7.6.2.40, \href{https://kerodon.net/tag/03FZ}{Tag\nobreakspace 03FZ}}]{Lur18}.
Factor $v^-\amalg_{\yo(B')}v^+$ as the cobase change $v^-\amalg_{\yo(B')}\id_{\operatorname{Corep}_{m-1}(B')}$ of $v^-$ along the first leg followed by the cobase change $\id_{\yo(P)}\amalg_{\yo(B')}v^+$ of $v^+$ along the second leg.
By pushout pasting \cite[{Proposition~7.6.2.40, \href{https://kerodon.net/tag/03FZ}{Tag\nobreakspace 03FZ}}]{Lur18}, this splits the bottom square into successive pushouts along $\const(v^-)$ via $u^-$ and along $\const(v^+)$ via $u^+$.
The resulting cocone with legs $\ell_P,\ell_{\mathrm{mid}},\ell_Q$ and homotopies $h^-,h^+$ therefore induces the asserted equivalence.
\end{proof}

\begin{lemma}[The pushed-out triple globe retracts onto $\operatorname{Corep}_\bullet(B')$]
\label{lem:nerve-triple-globe-retraction}
Let $n\geq0$, let $2\leq m\leq n$, and let $B\in\partial\Mol_m$.
Use the objects and maps of \lk{construction.5.2.5}{Construction\nobreakspace 5.2.5\null }.
\begin{enumerate}[label=\textup{(\roman*)}]
  \item\ilb{item:nerve-triple-globe-retraction-leaf-decomposition}
  The leaf inclusions of $\Gamma_\bullet$ are inert and its walking composite $\nabla_\bullet$ is active.
  The three pushed-out leaf maps induce an equivalence
  \begin{equations*}[rL]
    &\bigl(\operatorname{Corep}_\bullet(B')|_{\mathbb G_{\geq m}}\bigr)
      \mathop{\amalg}_{\const(\operatorname{Corep}_{m-1}(B'))}
      \bigl(\operatorname{Corep}_\bullet(B')|_{\mathbb G_{\geq m}}\bigr)\\
    &\qquad\mathop{\amalg}_{\const(\operatorname{Corep}_{m-1}(B'))}
      \bigl(\operatorname{Corep}_\bullet(B')|_{\mathbb G_{\geq m}}\bigr)
      \xrightarrow{\ \simeq\ }\widetilde\Gamma_\bullet,
  \end{equations*}
  with $u^+$ on each preceding leaf glued to $u^-$ on the following leaf.
  \item\ilb{item:nerve-triple-globe-retraction-identities}
  The maps $\widetilde\nabla$, $\widetilde\pi$, and $\widehat{\walkingid}_r$ satisfy the following identities:
  \begin{enumerate}[label=\textup{(\alph*)}]
    \item $\widetilde\pi\circ\widetilde\nabla\simeq\id$;
    \item $\widetilde\nabla\circ u^-\simeq\mathrm{in}_1\circ u^-$ and $\widetilde\nabla\circ u^+\simeq\mathrm{in}_3\circ u^+$;
    \item $\widetilde\pi\circ\mathrm{in}_1\simeq u^-\circ\widehat{\walkingid}_{m-1}$;
    \item $\widetilde\pi\circ\mathrm{in}_2\simeq\id$;
    \item $\widetilde\pi\circ\mathrm{in}_3\simeq u^+\circ\widehat{\walkingid}_{m-1}$;
    \item $\widehat{\walkingid}_{m-1}\circ u^\pm\simeq\id$ and $\const(\widehat{\walkingid}_{m-1}(c_m))\circ\widehat{\walkingid}_m\simeq\widehat{\walkingid}_{m-1}$.
  \end{enumerate}
\end{enumerate}
\end{lemma}
\begin{proof}[prf:nerve-triple-globe-retraction]
At $c_k\in\mathbb{G}_{\geq m}$, we have $\Gamma_k=\Sigma^{m-1}([3];c_{k-m},c_{k-m},c_{k-m})$ in $\Theta_n$.
Splitting off the third leaf and then separating the first two presents $\Gamma_k$ by two binary composite cocones (\lk{lemma.5.3.18}{Lemma\nobreakspace 5.3.18\null }), so the three leaf inclusions are inert (\lk{definition.5.1.3}{Definition\nobreakspace 5.1.3\null }).
The map $\nabla_k$ is $\nabla_{m-1,k}$ followed by a cobase change of $\nabla_{m-1,k}$, hence is active (\lk{section*.83}{Proposition\nobreakspace 1.2.15\null \nobreakspace\textup{{\textup  {(i)}}\null }}).
By \lk{proposition.1.1.28}{Proposition\nobreakspace 1.1.28\null }\lk{section*.63}{\textup{{\textup  {(iii)}}\null }\nobreakspace \textup{{\textup  {(a)}}\null }}--\lk{section*.66}{\textup{{\textup  {(iii)}}\null }\nobreakspace \textup{{\textup  {(d)}}\null }}, the maps $\Gamma_\bullet$, $\nabla_\bullet$, $\pi_\bullet$, and $\walkingid^{\bullet-r}$ ($r\in\{m-1,m\}$) are natural over $\mathbb{G}_{\geq m}$, commute with $\sigma|_{\Face_{m-1}}$, and satisfy the strict globular identities
\begin{equations*}[rL1rL]
  \pi_\bullet\circ\nabla_\bullet&=\id_{c_\bullet}, &
  \walkingid^{\bullet-(m-1)}\circ\sigma_{m-1}^\pm&=\id_{c_{m-1}},\\
  \nabla_\bullet\circ\sigma_{m-1}^-&=\mathrm{in}_1\circ\sigma_{m-1}^-, &
  \nabla_\bullet\circ\sigma_{m-1}^+&=\mathrm{in}_3\circ\sigma_{m-1}^+.
\end{equations*}
By \lk{corollary.5.1.10}{Corollary\nobreakspace 5.1.10\null }, applied pointwise to these two cocones,
\[
  \yo(\Gamma_\bullet)\simeq \yo(c_\bullet)\mathop{\amalg}_{\const(\yo(c_{m-1}))}\yo(c_\bullet)\mathop{\amalg}_{\const(\yo(c_{m-1}))}\yo(c_\bullet)
\]
in $\Fun(\mathbb{G}_{\geq m},\Seg(\underline{\Mol}_n))$.
By \cite[{Proposition~7.6.2.40, \href{https://kerodon.net/tag/03FZ}{Tag\nobreakspace 03FZ}}]{Lur18}, pushing out along $\const(\yo(\partial c_{m-1}))\to\const(\yo(B'))$ commutes with this $3$-leaf pushout, proving \lk{section*.464}{\textup{{\textup  {(i)}}\null }}.
It therefore transports the globular identities of $\nabla_\bullet$, $\pi_\bullet$, and $\walkingid^{\bullet-r}$ to the stated identities of \lk{section*.465}{\textup{{\textup  {(ii)}}\null }}.
\end{proof}

\begin{proposition}[Functorial collars exist]
\label{prop:nerve-collar-exists}
Let $1\leq m\leq n$ and let $B\in\partial\Mol_m$.
Use the inert face inclusions of \lk{notation.5.2.1}{Notation\nobreakspace 5.2.1\null }, the corepresenting objects of \lk{construction.5.2.3}{Construction\nobreakspace 5.2.3\null }, and, for $m\geq2$, the diagrams of \lk{construction.5.2.5}{Construction\nobreakspace 5.2.5\null }.
There exist, inductively in $m$, a diagram $\Col_\bullet(B)\colon\mathbb{G}_{\geq m}\to(\underline{\Mol}_n)^{\Inert}$ (writing $\Col(B):=\Col_m(B)$), a morphism $e_\bullet(B)\colon\operatorname{Corep}_\bullet(B)\to \yo(\Col_\bullet(B))$ in $\Fun(\mathbb{G}_{\geq m},\Seg(\underline{\Mol}_n))$, and an equivalence $\phi_B\colon\partial\Col(B)\xrightarrow{\simeq}B$ in $\partial\Mol_m$ satisfying:
\begin{enumerate}[label=\textup{(\roman*)}]
  \item\ilb{item:nerve-collar-exists-cocone-map}
  the restriction of $e_\bullet(B)$ to $\yo(c_\bullet)$ is a pointwise active mark $\mu_\bullet(B)\colon c_\bullet\Rightarrow\Col_\bullet(B)$, and its restriction to each representable face leg $\yo(B_j^\epsilon)$ of $\const(\yo(B))$ is induced by a pointwise inert map;
  \item\ilb{item:nerve-collar-exists-boundary-equiv}
  we have $e_m(B)\simeq e_{\Col(B)}\circ\operatorname{Corep}_m(\phi_B^{-1})$;
  \item\ilb{item:nerve-collar-dimension-one}
  for $m=1$, $\Col_\bullet(B)=c_\bullet$, the map $e_\bullet(B)$ is inverse to the equivalence $\yo(c_\bullet)\xrightarrow{\simeq}\operatorname{Corep}_\bullet(B)$, and $\phi_B\colon\partial c_1\xrightarrow{\simeq}B$ is the mark of $B$;
  \item\ilb{item:nerve-collar-inductive-construction}
  for $m\geq2$, writing $B=(P,Q,\tau)$ with $B'=\partial P\xrightarrow[\simeq]{\tau}\partial Q$, $C':=\Col_{m-1}(B')$, $\beta^\pm:=\Col_\bullet(B')(\sigma_{m-1}^\pm)\colon\const(C')\Rightarrow\Col_\bullet(B')|_{\mathbb{G}_{\geq m}}$, and forming the $m$-atoms (\lk{definition.3.3.1}{Definition\nobreakspace 3.3.1\null })
  \[
    A_B^-:=\At\bigl(P,C',\phi_{B'}^{-1}\bigr),
    \qquad
    A_B^+:=\At\bigl(C',Q,\tau\circ\phi_{B'}\bigr)
    \qquad\text{in }\Mol_m,
  \]
  we have at every $c_k\in\mathbb{G}_{\geq m}$ the iterated binary $(m-1)$-composite
  \[
    \Col_k(B)\simeq(\walkingid^{k-m})^*A_B^+\circ_{m-1}\Col_k(B')\circ_{m-1}(\walkingid^{k-m})^*A_B^-\in\Mol_k,
  \]
  with inert pushout legs $j^-,j_{\mathrm{mid}},j^+$ of $\Col_\bullet(B)$ gluing $f_{m-1}^+(A_B^-)$ to $\beta^-$ and $\beta^+$ to $f_{m-1}^-(A_B^+)$, whose Yoneda images $\yo(j^-),\yo(j_{\mathrm{mid}}),\yo(j^+)$ give in $\Fun(\mathbb{G}_{\geq m},\Seg(\underline{\Mol}_n))$ the pushout decomposition
  \begin{equations*}[rL]
    \yo\bigl(\Col_\bullet(B)\bigr)
    &\simeq\const\bigl(\yo(A_B^-)\bigr)\mathop{\amalg}_{\const(\yo(C'))}\bigl(\yo(\Col_\bullet(B'))|_{\mathbb{G}_{\geq m}}\bigr)\\
    &\qquad\mathop{\amalg}_{\const(\yo(C'))}\const\bigl(\yo(A_B^+)\bigr);
  \end{equations*}
  moreover, $e_\bullet(B)\colon\operatorname{Corep}_\bullet(B)\to \yo(\Col_\bullet(B))$ is obtained on the double pushout $\operatorname{Corep}_\bullet(B)$ (\lk{section*.462}{Lemma\nobreakspace 5.2.6\null \nobreakspace\textup{{\textup  {(ii)}}\null }}) by gluing
  \[
    \yo(j^-)\circ\const\bigl(\yo(f_{m-1}^-(A_B^-))\bigr),
    \qquad
    \widetilde\psi\circ\widetilde\nabla,
    \qquad
    \yo(j^+)\circ\const\bigl(\yo(f_{m-1}^+(A_B^+))\bigr),
  \]
  where $\widetilde\psi\colon\widetilde\Gamma_\bullet\to \yo(\Col_\bullet(B))$ is obtained on the $3$-leaf pushout $\widetilde\Gamma_\bullet$ (\lk{section*.464}{Lemma\nobreakspace 5.2.7\null \nobreakspace\textup{{\textup  {(i)}}\null }}) by gluing
  \[
    \yo(j^-)\circ\const(e_{A_B^-})\circ\widehat{\walkingid}_m,
    \qquad
    \yo(j_{\mathrm{mid}})\circ e_\bullet(B')|_{\mathbb{G}_{\geq m}},
    \qquad
    \yo(j^+)\circ\const(e_{A_B^+})\circ\widehat{\walkingid}_m.
  \]
\end{enumerate}
\end{proposition}
\begin{proof}[prf:nerve-collar-exists]
For $m=1$, the two components $c_0\to B_0^\pm$ of $\mu_B$ are equivalences (\lk{section*.276}{Theorem\nobreakspace 3.2.3\null \nobreakspace\textup{{\textup  {(ii)}}\null }}, \lk{lemma.3.1.18}{Lemma\nobreakspace 3.1.18\null }).
Hence so are the mark $\partial c_1\to B$, the induced map $\yo(\partial c_1)\to\yo(B)$, and its cobase change $\yo(c_\bullet)\to\operatorname{Corep}_\bullet(B)$.
The data of \lk{section*.469}{\textup{{\textup  {(iii)}}\null }} therefore exist, and they satisfy \lk{section*.467}{\textup{{\textup  {(i)}}\null }} and \lk{section*.468}{\textup{{\textup  {(ii)}}\null }}.

Now let $m\geq2$ and assume the proposition for $m-1$.
The category $(\Free_n)^{\Inert}\simeq\Cpd_n$ has small colimits, and its inclusion into $\Catn{n}$ preserves them (\lk{theorem.2.6.2}{Theorem\nobreakspace 2.6.2\null }, \lk{lemma.2.1.7}{Lemma\nobreakspace 2.1.7\null }).
Define $\Col_\bullet(B)$ as the pointwise pushout in $\Fun(\mathbb{G}_{\geq m},(\Free_n)^{\Inert})$,
\[
  \Col_\bullet(B):=\const(A_B^-)\mathop{\amalg}_{\const(C')}\bigl(\Col_\bullet(B')|_{\mathbb{G}_{\geq m}}\bigr)\mathop{\amalg}_{\const(C')}\const(A_B^+),
\]
with pushout legs $j^-,j_{\mathrm{mid}},j^+$ satisfying
\[
  j^-\circ\const\bigl(f_{m-1}^+(A_B^-)\bigr)\simeq j_{\mathrm{mid}}\circ\beta^-,
  \qquad
  j_{\mathrm{mid}}\circ\beta^+\simeq j^+\circ\const\bigl(f_{m-1}^-(A_B^+)\bigr).
\]

\emph{Step~1: $\Col_k(B)\simeq(\walkingid^{k-m})^*A_B^+\circ_{m-1}\Col_k(B')\circ_{m-1}(\walkingid^{k-m})^*A_B^-$.}
Naturality of the active mark $\mu_\bullet(B')\colon c_\bullet\Rightarrow\Col_\bullet(B')$ along $\sigma_{m-1}^\pm\colon c_{m-1}\to c_k$ ($k\geq m$) gives active--inert factorizations $\mu_k(B')\circ\sigma_{m-1}^\pm\simeq\beta^\pm_{c_k}\circ\mu_{m-1}(B')$, so $\partial_{m-1}^\pm\Col_k(B')\simeq C'$ with inert inclusion $\beta^\pm_{c_k}$ (\lk{section*.88}{Proposition\nobreakspace 1.2.15\null \nobreakspace\textup{{\textup  {(vi)}}\null }}).
By induction on $k-m$ from \lk{section*.309}{Lemma\nobreakspace 3.4.1\null \nobreakspace\textup{{\textup  {(i)}}\null }}, the $(m-1)$-faces of $(\walkingid^{k-m})^*A_B^\pm$ are those of $A_B^\pm$, with the same inert face inclusions.
By this and \lk{section*.277}{Theorem\nobreakspace 3.2.3\null \nobreakspace\textup{{\textup  {(iii)}}\null }}, at every $c_k\in\mathbb{G}_{\geq m}$ the pushout $\Col_k(B)$ is the underlying category of the iterated binary $(m-1)$-composite
\[
  \Col_k(B)\simeq(\walkingid^{k-m})^*A_B^+\circ_{m-1}\Col_k(B')\circ_{m-1}(\walkingid^{k-m})^*A_B^-\in\Mol_k.
\]
Hence $\Col_\bullet(B)$ takes values in $(\underline{\Mol}_n)^{\Inert}$, and \lk{corollary.5.1.10}{Corollary\nobreakspace 5.1.10\null } applied pointwise yields the pushout decomposition for $\yo(\Col_\bullet(B))$ in $\Fun(\mathbb{G}_{\geq m},\Seg(\underline{\Mol}_n))$ with legs $\yo(j^-),\yo(j_{\mathrm{mid}}),\yo(j^+)$.

\emph{Step~2: the leaf and double-pushout gluings define $\widetilde\psi$ and $e_\bullet(B)$.}
Identify $\partial_{<m-1}A_B^\pm$ with $B'$ via the defining boundaries of $A_B^-$ and $A_B^+$.
By the natural face squares of $A_B^-$ and $A_B^+$ (\lk{section*.456}{Lemma\nobreakspace 5.2.4\null \nobreakspace\textup{{\textup  {(ii)}}\null }}) and the inductive identification $e_{m-1}(B')\simeq e_{C'}\circ\operatorname{Corep}_{m-1}(\phi_{B'}^{-1})$, we obtain the face-compatibility equivalences
\begin{equations*}[rL1rL]
  e_{A_B^-}\circ u_{c_m}^-&\simeq \yo\bigl(f_{m-1}^-(A_B^-)\bigr)\circ v^-, &
  e_{A_B^-}\circ u_{c_m}^+&\simeq \yo\bigl(f_{m-1}^+(A_B^-)\bigr)\circ e_{m-1}(B'),\\
  e_{A_B^+}\circ u_{c_m}^-&\simeq \yo\bigl(f_{m-1}^-(A_B^+)\bigr)\circ e_{m-1}(B'), &
  e_{A_B^+}\circ u_{c_m}^+&\simeq \yo\bigl(f_{m-1}^+(A_B^+)\bigr)\circ v^+.
\end{equations*}
We have $\widehat{\walkingid}_m\circ u^\pm\simeq\const(u_{c_m}^\pm)$, and naturality of $e_\bullet(B')$ gives $e_\bullet(B')|_{\mathbb{G}_{\geq m}}\circ u^\pm\simeq \yo(\beta^\pm)\circ\const(e_{m-1}(B'))$.
Consequently, the pushout homotopies $\yo(j^-)\circ\const(\yo(f_{m-1}^+(A_B^-)))\simeq \yo(j_{\mathrm{mid}})\circ \yo(\beta^-)$ and $\yo(j_{\mathrm{mid}})\circ \yo(\beta^+)\simeq \yo(j^+)\circ\const(\yo(f_{m-1}^-(A_B^+)))$ glue the three leaf maps along $\const(e_{m-1}(B'))$ into $\widetilde\psi\colon\widetilde\Gamma_\bullet\to \yo(\Col_\bullet(B))$.
Because $\widetilde\nabla\circ u^-\simeq\mathrm{in}_1\circ u^-$ and $\widetilde\nabla\circ u^+\simeq\mathrm{in}_3\circ u^+$ (\lk{section*.465}{Lemma\nobreakspace 5.2.7\null \nobreakspace\textup{{\textup  {(ii)}}\null }}), the outer identities above glue $\yo(j^-)\circ\const(\yo(f_{m-1}^-(A_B^-)))$, $\widetilde\psi\circ\widetilde\nabla$, and $\yo(j^+)\circ\const(\yo(f_{m-1}^+(A_B^+)))$ on the double pushout $\operatorname{Corep}_\bullet(B)$ (\lk{section*.462}{Lemma\nobreakspace 5.2.6\null \nobreakspace\textup{{\textup  {(ii)}}\null }}) into $e_\bullet(B)\colon\operatorname{Corep}_\bullet(B)\to \yo(\Col_\bullet(B))$.

\emph{Step~3: $\phi_B\colon\partial\Col(B)\xrightarrow{\simeq}B$ and $e_m(B)\simeq e_{\Col(B)}\circ\operatorname{Corep}_m(\phi_B^{-1})$.}
Restricted to $\yo(c_k)$, $e_k(B)$ equals $(\widetilde\psi\circ\widetilde\nabla)|_{\yo(c_k)}$, which by \lk{section*.277}{Theorem\nobreakspace 3.2.3\null \nobreakspace\textup{{\textup  {(iii)}}\null }} is the active composite mark $\mu_{\Col_k(B)}\colon c_k\actto\Col_k(B)$.
On each representable face leg of $\yo(B)=\yo(P)\amalg_{\yo(B')}\yo(Q)$, $e_k(B)$ is induced by an inert composite with $j^-,j_{\mathrm{mid}},j^+$ (\lk{section*.84}{Proposition\nobreakspace 1.2.15\null \nobreakspace\textup{{\textup  {(ii)}}\null }}).
At $k=m$, by full faithfulness of $\yo$, $e_m(B)$ represents an objectwise active--inert factorization $c|_{\Face_m}\xactto[\mu_B]B_\bullet\inertto\const(\Col(B))$ of $\mu_{\Col(B)}\circ\sigma|_{\Face_m}$ in $\Fun(\Face_m,\Catn{n})$.
By uniqueness of objectwise active--inert factorizations (\lk{proposition.1.2.15}{Proposition\nobreakspace 1.2.15\null }, \lk{lemma.1.2.10}{Lemma\nobreakspace 1.2.10\null }, \cite[{Corollary~9.6.8.16, \href{https://kerodon.net/tag/04PV}{Tag\nobreakspace 04PV}}]{Lur18}) and \lk{lemma.3.1.8}{Lemma\nobreakspace 3.1.8\null }, this gives an equivalence $\phi_B\colon\partial\Col(B)\xrightarrow{\simeq}B$ in $\partial\Mol_m$, namely the diagonal of the unique factorization, with $e_m(B)\simeq e_{\Col(B)}\circ\operatorname{Corep}_m(\phi_B^{-1})$.
\end{proof}

\begin{definition}[The collar of a profile]
\label{def:nerve-collar}
For $1\leq m\leq n$ and $B\in\partial\Mol_m$, the data $(\Col_\bullet(B),e_\bullet(B),\phi_B)$ of \lk{proposition.5.2.8}{Proposition\nobreakspace 5.2.8\null } (together with $A_B^\pm$, $\beta^\pm$, $j^-,j_{\mathrm{mid}},j^+$, and $\widetilde\psi$ for $m\geq2$) are the \emph{collar} of $B$.
\end{definition}

\begin{lemma}[Collar retractions and the collar collapse]
\label{lem:nerve-collar-labels}
Let $1\leq m\leq n$ and let $B\in\partial\Mol_m$, with collar $(\Col_\bullet(B),e_\bullet(B),\phi_B)$ (\lk{definition.5.2.9}{Definition\nobreakspace 5.2.9\null }).
\begin{enumerate}[label=\textup{(\roman*)}]
  \item\ilb{item:nerve-collar-labels-homotopy-retraction-comparison}
  In $\Fun(\mathbb{G}_{\geq m},\Seg(\underline{\Mol}_n))$, there exist a morphism $\tilde t_\bullet(B)\colon \yo(\Col_\bullet(B))\to\operatorname{Corep}_\bullet(B)$ and a homotopy $H_\bullet(B)\colon\tilde t_\bullet(B)\circ e_\bullet(B)\simeq\id_{\operatorname{Corep}_\bullet(B)}$.
  \item\ilb{item:nerve-collar-labels-collapse-active-molecular-map}
  There is a morphism $d_B\colon\Col(B)\to\At(B)$ in $\Mol_m$ such that:
  \begin{enumerate}[label=\textup{(\alph*)}]
    \item $\yo(d_B)\simeq q_B\circ\tilde t_m(B)$;
    \item $\eta_B^{-1}\circ\partial d_B\simeq\phi_B$ in $\partial\Mol_m$;
    \item the composite homotopy
    \[
      \yo(d_B)\circ e_m(B)
      \simeq e_{\At(B)}\circ\operatorname{Corep}_m(\partial d_B\circ\phi_B^{-1})
      \simeq q_B,
    \]
    given by \lk{section*.468}{Proposition\nobreakspace 5.2.8\null \nobreakspace\textup{{\textup  {(ii)}}\null }}, the functoriality of \lk{section*.456}{Lemma\nobreakspace 5.2.4\null \nobreakspace\textup{{\textup  {(ii)}}\null }} along $d_B$, and \textup{(b)}, agrees under \textup{(a)} with $q_B\circ H_m(B)$.
  \end{enumerate}
\end{enumerate}
\end{lemma}
\begin{proof}[prf:nerve-collar-labels]
We induct on $m\geq1$.
For $m=1$, $e_\bullet(B)$ is an equivalence (\lk{section*.469}{Proposition\nobreakspace 5.2.8\null \nobreakspace\textup{{\textup  {(iii)}}\null }}).
Let $\tilde t_\bullet(B)\colon\yo(c_\bullet)\xrightarrow{\simeq}\operatorname{Corep}_\bullet(B)$ be its inverse, let $H_\bullet(B)$ be the resulting homotopy, and let $d_B\colon c_1\to\At(B)$ be the mark of $\At(B)$.
Then \textup{(a)} holds because $q_B$ restricts to this mark on $\yo(c_1)$ (\lk{section*.452}{Construction\nobreakspace 5.2.3\null \nobreakspace\textup{{\textup  {(2)}}\null }}), and \textup{(b)} holds because $\partial\Mol_1\simeq\ast$.
Restriction along $\yo(c_1)\xrightarrow{\simeq}\operatorname{Corep}_1(B)$ carries both homotopies in \textup{(c)} to the constant homotopy at the mark of $\At(B)$.

Now let $m\geq2$, assume \lk{section*.472}{\textup{{\textup  {(i)}}\null }}--\lk{section*.473}{\textup{{\textup  {(ii)}}\null }} for $m-1$, and keep the notation $B=(P,Q,\tau)$, $B'=\partial P\xrightarrow[\simeq]{\tau}\partial Q$, $C'=\Col_{m-1}(B')$, $T=\At(B')$, $\varepsilon_P,\varepsilon_Q$, $v^\pm$, $\ell_P,\ell_{\mathrm{mid}},\ell_Q$, and $h^\pm$ of \lk{construction.5.2.5}{Construction\nobreakspace 5.2.5\null } and \lk{definition.5.2.9}{Definition\nobreakspace 5.2.9\null }.
By \lk{section*.473}{\textup{{\textup  {(ii)}}\null }} for $B'$ and the triangle identities $\partial\varepsilon_P\circ\eta_{B'}\simeq\id_{B'}$ and $\partial\varepsilon_Q\circ\eta_{B'}\simeq\tau$, we have $\partial(\varepsilon_P\circ d_{B'})\simeq\phi_{B'}$ and $\partial(\varepsilon_Q\circ d_{B'})\simeq\tau\circ\phi_{B'}$ in $\partial\Mol_{m-1}$.
Transposing $(\id_P,\varepsilon_P\circ d_{B'})\colon\partial A_B^-\to\partial(\walkingid^*P)$ and $(\varepsilon_Q\circ d_{B'},\id_Q)\colon\partial A_B^+\to\partial(\walkingid^*Q)$ under $\At\dashv\partial$ (\lk{theorem.3.3.3}{Theorem\nobreakspace 3.3.3\null }) yields morphisms $\delta_B^-\colon A_B^-\to\walkingid^*P$ and $\delta_B^+\colon A_B^+\to\walkingid^*Q$ in $\Mol_m$ with
\[
  \partial_{m-1}^-\delta_B^-\simeq\id_P,
  \qquad
  \partial_{m-1}^+\delta_B^-\simeq\varepsilon_P\circ d_{B'},
  \qquad
  \partial_{m-1}^-\delta_B^+\simeq\varepsilon_Q\circ d_{B'},
  \qquad
  \partial_{m-1}^+\delta_B^+\simeq\id_Q
\]
in $\Mol_{m-1}$.

\emph{Step~1: construction of $\tilde t_\bullet(B)$.}
On the $3$-term pushout decomposition of $\yo(\Col_\bullet(B))$ from \lk{section*.470}{Proposition\nobreakspace 5.2.8\null \nobreakspace\textup{{\textup  {(iv)}}\null }}, consider the left span diagram in $\Fun(\mathbb{G}_{\geq m},\Seg(\underline{\Mol}_n))$,
\[
  \dg{68}{381.28047pt}{40.14195pt}{35.65704pt}
\]
and its symmetric right counterpart, obtained by replacing $A_B^-$, $\delta_B^-$, $f_{m-1}^+$, $\beta^-$, $v^-$, $u^-$, and $P$ by $A_B^+$, $\delta_B^+$, $f_{m-1}^-$, $\beta^+$, $v^+$, $u^+$, and $Q$.
The inner squares commute by naturality of $\tilde t_\bullet(B')$ along $\sigma_{m-1}^\pm$.
The left outer square commutes because $f_{m-1}^+(\walkingid^*P)=\id_P$ (\lk{section*.309}{Lemma\nobreakspace 3.4.1\null \nobreakspace\textup{{\textup  {(i)}}\null }}) and \lk{section*.461}{Lemma\nobreakspace 5.2.6\null \nobreakspace\textup{{\textup  {(i)}}\null }} give
\[
  \yo\bigl(\delta_B^-\circ f_{m-1}^+(A_B^-)\bigr)
  \simeq \yo(\varepsilon_P\circ d_{B'})
  \simeq \yo(\varepsilon_P)\circ q_{B'}\circ\tilde t_{m-1}(B')
  \simeq v^-\circ\tilde t_{m-1}(B'),
\]
and symmetrically for the right outer square.
Composing the pushout legs with $\ell_P$, $\ell_{\mathrm{mid}}$, and $\ell_Q$ and gluing via $h^\pm\circ\const(\tilde t_{m-1}(B'))$ defines $\tilde t_\bullet(B)\colon \yo(\Col_\bullet(B))\to\operatorname{Corep}_\bullet(B)$ in $\Fun(\mathbb{G}_{\geq m},\Seg(\underline{\Mol}_n))$.

\emph{Step~2: the $3$-leaf homotopy $\widetilde H\colon\tilde t_\bullet(B)\circ\widetilde\psi\simeq\ell_{\mathrm{mid}}\circ\widetilde\pi$.}
Because $\walkingid\circ\sigma|_{\Face_{m-1}}=\sigma|_{\Face_{m-1}}$ (\lk{section*.64}{Proposition\nobreakspace 1.1.28\null \nobreakspace\textup{{\textup  {(iii)}}\null }\nobreakspace\textup{{\textup  {(b)}}\null }}) and $f_{<m-1}(\walkingid^*P)=f(P)$ (\lk{section*.309}{Lemma\nobreakspace 3.4.1\null \nobreakspace\textup{{\textup  {(i)}}\null }}), we have $e_{\walkingid^*P}\simeq v^-\circ\widehat{\walkingid}_{m-1}(c_m)$ and, symmetrically, $e_{\walkingid^*Q}\circ\operatorname{Corep}_m(\tau)\simeq v^+\circ\widehat{\walkingid}_{m-1}(c_m)$.
Cocone functoriality (\lk{section*.456}{Lemma\nobreakspace 5.2.4\null \nobreakspace\textup{{\textup  {(ii)}}\null }}) along $\delta_B^-$ and $\delta_B^+$ in $\Mol_m$ therefore yields homotopies
\[
  \alpha_{\delta_B^-}\colon \yo(\delta_B^-)\circ e_{A_B^-}\simeq v^-\circ\widehat{\walkingid}_{m-1}(c_m),
  \qquad
  \alpha_{\delta_B^+}\colon \yo(\delta_B^+)\circ e_{A_B^+}\simeq v^+\circ\widehat{\walkingid}_{m-1}(c_m).
\]
We construct a homotopy $\widetilde H\colon\tilde t_\bullet(B)\circ\widetilde\psi\simeq\ell_{\mathrm{mid}}\circ\widetilde\pi$ on the $3$-leaf pushout $\widetilde\Gamma_\bullet$ (\lk{lemma.5.2.7}{Lemma\nobreakspace 5.2.7\null }) using $\const(\widehat{\walkingid}_{m-1}(c_m))\circ\widehat{\walkingid}_m\simeq\widehat{\walkingid}_{m-1}$ on the three leaves:
\begin{enumerate}[label=\textup{(\alph*)}]
  \item on leaf~$1$, compose $\ell_P\circ\const(\alpha_{\delta_B^-})\circ\widehat{\walkingid}_m$ with $h^-\circ\widehat{\walkingid}_{m-1}$;
  \item on leaf~$2$, take $\ell_{\mathrm{mid}}\circ H_\bullet(B')|_{\mathbb{G}_{\geq m}}$;
  \item on leaf~$3$, compose $\ell_Q\circ\const(\alpha_{\delta_B^+})\circ\widehat{\walkingid}_m$ with $h^+\circ\widehat{\walkingid}_{m-1}$.
\end{enumerate}
At the first interface $\const(\operatorname{Corep}_{m-1}(B'))$, where $\mathrm{in}_1\circ u^+$ is glued to $\mathrm{in}_2\circ u^-$, restrict the homotopy on leaf~$1$ along $u^+$ and the homotopy on leaf~$2$ along $u^-$.
By face naturality along $\delta_B^-$, \lk{section*.473}{\textup{{\textup  {(ii)}}\null }} for $B'$, and \lk{section*.461}{Lemma\nobreakspace 5.2.6\null \nobreakspace\textup{{\textup  {(i)}}\null }}, the leaf-$1$ restriction identifies $\alpha_{\delta_B^-}\circ u_{c_m}^+$ with $\yo(\varepsilon_P)\circ q_{B'}\circ H_{m-1}(B')\simeq v^-\circ H_{m-1}(B')$.
By naturality of $H_\bullet(B')$, the leaf-$2$ restriction is $\ell_{\mathrm{mid}}\circ u^-\circ\const(H_{m-1}(B'))$.
Let $r':=\tilde t_{m-1}(B')\circ e_{m-1}(B')$ and $H':=H_{m-1}(B')\colon r'\simeq\id_{\operatorname{Corep}_{m-1}(B')}$.
Since $\widehat{\walkingid}_{m-1}\circ u^+\simeq\id$, the naturality square of $h^-\colon\ell_P\circ\const(v^-)\simeq\ell_{\mathrm{mid}}\circ u^-$ along $\const(H')$ glues leaves~$1$ and~$2$:
\[
  \dg{69}{237.84145pt}{34.76627pt}{35.22853pt}
\]
On the second interface the symmetric naturality square of $h^+$ along $\const(H')$ glues leaves~$2$ and~$3$, defining $\widetilde H$.

\emph{Step~3: assembly of $H_\bullet(B)\colon\tilde t_\bullet(B)\circ e_\bullet(B)\simeq\id_{\operatorname{Corep}_\bullet(B)}$.}
Precomposing $\widetilde H$ with $\widetilde\nabla$ and using $\widetilde\pi\circ\widetilde\nabla\simeq\id$ (\lk{section*.465}{Lemma\nobreakspace 5.2.7\null \nobreakspace\textup{{\textup  {(ii)}}\null }}) gives $H_{\mathrm{mid}}\colon\tilde t_\bullet(B)\circ e_\bullet(B)\circ\ell_{\mathrm{mid}}\simeq\ell_{\mathrm{mid}}$.
On $\const(\yo(P))$ and $\const(\yo(Q))$, $\partial_{m-1}^-\delta_B^-\simeq\id_P$ and $\partial_{m-1}^+\delta_B^+\simeq\id_Q$ yield homotopies $H_P\colon\tilde t_\bullet(B)\circ e_\bullet(B)\circ\ell_P\simeq\ell_P$ and $H_Q\colon\tilde t_\bullet(B)\circ e_\bullet(B)\circ\ell_Q\simeq\ell_Q$.
Because $\widetilde\nabla\circ u^-\simeq\mathrm{in}_1\circ u^-$ and $\pi_\bullet\circ\nabla_\bullet\circ\sigma_{m-1}^-=\sigma_{m-1}^-$ in $\Theta_n$, the restriction of $H_{\mathrm{mid}}$ along $u^-$ is the leaf-$1$ homotopy at $u^-$.
Its first step $\ell_P\circ\const(\alpha_{\delta_B^-}\circ u_{c_m}^-)$ identifies with $H_P\circ\const(v^-)$ by face naturality along $\delta_B^-$, compatibly with $\tilde t_\bullet(B)e_\bullet(B)(h^-)$, and its second step is $h^-$.
The symmetric comparison along $u^+$ glues $H_{\mathrm{mid}}$ to $H_Q$, so $H_P$, $H_{\mathrm{mid}}$, and $H_Q$ glue on the double pushout $\operatorname{Corep}_\bullet(B)$ into $H_\bullet(B)\colon\tilde t_\bullet(B)\circ e_\bullet(B)\simeq\id_{\operatorname{Corep}_\bullet(B)}$ in $\Fun(\mathbb{G}_{\geq m},\Seg(\underline{\Mol}_n))$, proving \lk{section*.472}{\textup{{\textup  {(i)}}\null }}.

\emph{Assertion~\lk{section*.473}{\textup{{\textup  {(ii)}}\null }}.}
By full faithfulness of $\yo\colon\underline{\Mol}_n\hookrightarrow\Seg(\underline{\Mol}_n)$, $q_B\circ\tilde t_m(B)$ is represented by a functor $d_B\colon\Col(B)\to\At(B)$ in $\underline{\Mol}_n$.
Since $\operatorname{Corep}_m(B)=\yo(c_m)\amalg_{\yo(\partial c_m)}\yo(B)$, restricting $\Lambda_B:=q_B\circ H_m(B)\colon \yo(d_B)\circ e_m(B)\simeq q_B$ in $\Map_{\Seg(\underline{\Mol}_n)}(\operatorname{Corep}_m(B),\yo(\At B))$ along $\yo(c_m)$ yields via full faithfulness of $\yo$ a marking homotopy $\alpha_{d_B}\colon d_B\circ\mu_{\Col B}\simeq\mu_{\At B}$, lifting $d_B$ to $\Mol_m$.
The remaining data of $\Lambda_B$ identify with a diagonal filler, having diagonal $\phi_B\colon\partial\Col(B)\xrightarrow{\simeq}B$, for the objectwise active--inert lifting square in $\Fun(\Face_m,\Catn{n})$
\[
  \dg{70}{185.27158pt}{32.76227pt}{33.66513pt}
\]
whose commutativity homotopy is induced by $\alpha_{d_B}$.
Meanwhile, applying \lk{lemma.3.1.8}{Lemma\nobreakspace 3.1.8\null } to $d_B\in\Mol_m$ produces a diagonal filler of the same lifting square with diagonal $\eta_B^{-1}\circ\partial d_B$ and $2$-cell encoding the cocone functoriality homotopy of $d_B$.
Because the space of diagonal fillers is contractible (\lk{proposition.1.2.15}{Proposition\nobreakspace 1.2.15\null }, \lk{lemma.1.2.10}{Lemma\nobreakspace 1.2.10\null }, \cite[{Corollary~9.6.8.16, \href{https://kerodon.net/tag/04PV}{Tag\nobreakspace 04PV}}]{Lur18}) and $\partial\Mol_m\hookrightarrow\Fun(\Face_m,\Catn{n})_{c|_{\Face_m}/}$ is fully faithful (\lk{section*.276}{Theorem\nobreakspace 3.2.3\null \nobreakspace\textup{{\textup  {(ii)}}\null }}, \lk{section*.256}{Lemma\nobreakspace 3.1.8\null \nobreakspace\textup{{\textup  {(ii)}}\null }}, \lk{lemma.3.1.3}{Lemma\nobreakspace 3.1.3\null }), these two fillers are equivalent.
The equivalence of their diagonals is \textup{(b)}, and the identification of their homotopies over $\alpha_{d_B}$ is \textup{(c)}.
\end{proof}

\begin{definition}[The collar retraction and collapse]
\label{def:nerve-collar-collapse}
For $1\leq m\leq n$ and $B\in\partial\Mol_m$, the \emph{collar retraction} $\tilde t_\bullet(B)\colon \yo(\Col_\bullet(B))\to\operatorname{Corep}_\bullet(B)$, the homotopy $H_\bullet(B)\colon\tilde t_\bullet(B)\circ e_\bullet(B)\simeq\id_{\operatorname{Corep}_\bullet(B)}$, and the \emph{collar collapse} $d_B\colon\Col(B)\to\At(B)$ in $\Mol_m$ are those of \lk{lemma.5.2.10}{Lemma\nobreakspace 5.2.10\null }.
\end{definition}

\begin{theorem}[The collar theorem]
\label{thm:nerve-collar}
Let $n\geq0$, let $1\leq k\leq n$, and let $B\in\partial\Mol_k$.
Then the atomic cocone map
\[
  q_B\colon\operatorname{Corep}_k(B)\xrightarrow{\ \simeq\ }\yo(\At B)
\]
of \lk{construction.5.2.3}{Construction\nobreakspace 5.2.3\null } is an equivalence in $\Seg(\underline{\Mol}_n)$.
Hence for every $F\in\Seg(\underline{\Mol}_n)$, precomposition with $q_B$ followed by the equivalence of \lk{section*.455}{Lemma\nobreakspace 5.2.4\null \nobreakspace\textup{{\textup  {(i)}}\null }} is an equivalence
\[
  q_B^*\colon F\bigl(\At(B)\bigr)\xrightarrow{\ \simeq\ }R_B(F)
\]
in $\Spa$, naturally in $F$.
\end{theorem}
\begin{proof}[prf:nerve-collar]
Let $\tilde t_k(B)$, $H_k(B)$, and $d_B\colon\Col(B)\to\At(B)$ be given by \lk{definition.5.2.11}{Definition\nobreakspace 5.2.11\null }, and let $h_B\colon\At(B)\to\Col(B)$ in $\Mol_k$ be the transpose of $\phi_B^{-1}\colon B\xrightarrow{\simeq}\partial\Col(B)$ under $\At\dashv\partial$ (\lk{theorem.3.3.3}{Theorem\nobreakspace 3.3.3\null }), so $\partial h_B\circ\eta_B\simeq\phi_B^{-1}$ in $\partial\Mol_k$.
By cocone functoriality (\lk{section*.456}{Lemma\nobreakspace 5.2.4\null \nobreakspace\textup{{\textup  {(ii)}}\null }}) along $h_B$, we have $\yo(h_B)\circ q_B\simeq e_{\Col(B)}\circ\operatorname{Corep}_k(\phi_B^{-1})\simeq e_k(B)$ (\lk{definition.5.2.9}{Definition\nobreakspace 5.2.9\null }).
Put $s_B:=\tilde t_k(B)\circ \yo(h_B)\colon \yo(\At B)\to\operatorname{Corep}_k(B)$ in $\Seg(\underline{\Mol}_n)$.
Then
\[
  s_B\circ q_B=\tilde t_k(B)\circ \yo(h_B)\circ q_B\simeq\tilde t_k(B)\circ e_k(B)\xrightarrow[\ \simeq\ ]{\ H_k(B)\ }\id_{\operatorname{Corep}_k(B)}.
\]
Conversely, since $\eta_B^{-1}\circ\partial d_B\simeq\phi_B$ (\lk{section*.473}{Lemma\nobreakspace 5.2.10\null \nobreakspace\textup{{\textup  {(ii)}}\null }}), we have $\partial(d_B\circ h_B)\circ\eta_B\simeq\partial d_B\circ\phi_B^{-1}\simeq\eta_B$ in $\partial\Mol_k$, so transposing back under $\At\dashv\partial$ gives $d_B\circ h_B\simeq\id_{\At(B)}$ in $\Mol_k$; hence
\[
  q_B\circ s_B=q_B\circ\tilde t_k(B)\circ \yo(h_B)\simeq \yo(d_B)\circ \yo(h_B)\simeq \yo(d_B\circ h_B)\simeq\id_{\yo(\At B)}.
\]
Thus $q_B\colon\operatorname{Corep}_k(B)\xrightarrow{\simeq}\yo(\At B)$ is an equivalence in $\Seg(\underline{\Mol}_n)$, and applying $\Map_{\Seg(\underline{\Mol}_n)}(-,F)$ yields $q_B^*\colon F(\At B)\xrightarrow{\simeq}R_B(F)$ for every $F\in\Seg(\underline{\Mol}_n)$ by \lk{section*.455}{Lemma\nobreakspace 5.2.4\null \nobreakspace\textup{{\textup  {(i)}}\null }}.
\end{proof}

\section{Segal presheaves on \texorpdfstring{$\Theta_n$}{Theta\_n}}\label{sec:nerve-theta-segal}

\lk{proposition.5.3.7}{Proposition\nobreakspace 5.3.7\null } identifies $\Seg(\Theta_n)$ with reduced Segal $n$-fold spaces without completeness.
It is the case $(k,m)=(n,0)$ of Haugseng's comparison (\lk{proposition.A.3.19}{Proposition\nobreakspace A.3.19\null }).

\begin{definition}[Segal presheaves on $\Theta_n$]
\label{def:nerve-theta-segal}
Let $n\geq0$, with $\Theta_n$ and its suspension as in \lk{notation.1.1.12}{Notation\nobreakspace 1.1.12\null }, and write $\yo\colon\Theta_n\hookrightarrow\PSh(\Theta_n)$ for Yoneda.
Let $\mathrm{Segal}_{\Theta_n}$ be the small set consisting, for every $0\leq s<n$, every $0<k<m$, and every $u_1,\ldots,u_m\in\Theta_{n-s-1}$, of the binary-partition map
\begin{equations*}[rL]
  &\yo\bigl(\Sigma^s(\{0,\ldots,k\};u_1,\ldots,u_k)\bigr)
    \mathop{\amalg}_{\yo(c_s)}
    \yo\bigl(\Sigma^s(\{k,\ldots,m\};u_{k+1},\ldots,u_m)\bigr)\\
  &\hspace{5em}\longrightarrow \yo\bigl(\Sigma^s([m];u_1,\ldots,u_m)\bigr).
\end{equations*}
Write $S_{\Theta_n}$ for its strongly saturated closure.
A presheaf on $\Theta_n$ is \emph{Segal} if it is local for these maps; write
\[
  \Seg(\Theta_n):=S_{\Theta_n}^{-1}\PSh(\Theta_n)
  \hookrightarrow\PSh(\Theta_n)
\]
for the full subcategory of Segal presheaves.
\end{definition}

\begin{construction}[The grid functor]
\label{con:nerve-theta-grid-models}
Let $n\geq0$.
Define $\delta_0=\id_\ast$ and, recursively for $n\geq1$,
\[
  \delta_n\colon\Delta^{\times n}\longrightarrow\Theta_n,
  \qquad
  \delta_n([m],\mathbf k)
    =([m];\delta_{n-1}(\mathbf k),\ldots,\delta_{n-1}(\mathbf k)).
\]
For a morphism $(\phi,\mathbf f)\colon([m],\mathbf k)\to([l],\mathbf h)$, its outer ordinal map is $\phi$ and every wreath component is $\delta_{n-1}(\mathbf f)$.
\end{construction}

\begin{definition}[Reduced Segal $n$-fold spaces as local objects]
\label{def:nerve-reduced-segal-generators}
Let $n\geq0$, and write $\yo_{\Delta^{\times n}}\colon\Delta^{\times n}\hookrightarrow\PSh(\Delta^{\times n})$ for the Yoneda embedding.
For $n\geq1$, $X\in\PSh(\Delta)$, and $Y\in\PSh(\Delta^{\times(n-1)})$, write $X\boxtimes Y\in\PSh(\Delta^{\times n})$ for the exterior product $([m],\mathbf r)\mapsto X([m])\times Y(\mathbf r)$.
Define small sets $\mathrm{Segal}_{\Delta^{\times n}}$ and $\mathrm{Glob}_{\Delta^{\times n}}$ of morphisms in $\PSh(\Delta^{\times n})$ recursively as follows: for $n=0$, put $\mathrm{Segal}_{\Delta^{\times0}}:=\varnothing$ and $\mathrm{Glob}_{\Delta^{\times0}}:=\varnothing$; for $n\geq1$, let:
\begin{enumerate}[label=\textup{(\arabic*)}]
  \item\ilb{item:nerve-reduced-segal-outer}
  the \emph{outer Segal maps} be, for every $0<k<m$ and every $\mathbf r\in\Delta^{\times(n-1)}$, the binary-partition maps
  \[
    \bigl(\yo_\Delta\{0,\ldots,k\}\mathop{\amalg}_{\yo_\Delta\{k\}}\yo_\Delta\{k,\ldots,m\}\bigr)\boxtimes \yo_{\Delta^{\times(n-1)}}(\mathbf r)
    \longrightarrow \yo_\Delta[m]\boxtimes \yo_{\Delta^{\times(n-1)}}(\mathbf r);
  \]
  \item\ilb{item:nerve-reduced-segal-inner}
  the \emph{inner Segal maps} be, for every $m\geq0$ and every $f\in\mathrm{Segal}_{\Delta^{\times(n-1)}}$, the maps $\yo_\Delta[m]\boxtimes f$;
  \item\ilb{item:nerve-reduced-segal-glob}
  $\mathrm{Glob}_{\Delta^{\times n}}$ consist, for every $1\leq i<n$ and all $m_1,\ldots,m_{i-1},m_{i+1},\ldots,m_n\geq0$, of the maps
  \[
    \yo_{\Delta^{\times n}}\bigl([m_1],\ldots,[m_{i-1}],[0],[m_{i+1}],\ldots,[m_n]\bigr)
    \longrightarrow \yo_{\Delta^{\times n}}\bigl([m_1],\ldots,[m_{i-1}],[0],[0],\ldots,[0]\bigr)
  \]
  induced by the unique morphism $([m_{i+1}],\ldots,[m_n])\to([0],\ldots,[0])$ in $\Delta^{\times(n-i)}$.
\end{enumerate}
Let $\mathrm{Segal}_{\Delta^{\times n}}$ be the union of the outer and inner Segal maps, let $S_{\Delta^{\times n}}$ be the strongly saturated class generated by $\mathrm{Segal}_{\Delta^{\times n}}\cup\mathrm{Glob}_{\Delta^{\times n}}$, and write
\[
  \Seg^{\mathrm{red}}(\Delta^{\times n}):=S_{\Delta^{\times n}}^{-1}\PSh(\Delta^{\times n})
  \hookrightarrow\PSh(\Delta^{\times n})
\]
for the full subcategory of $S_{\Delta^{\times n}}$-local objects.
\end{definition}

\begin{lemma}[Accessible localizations and reduced Segal $n$-fold spaces]
\label{lem:nerve-theta-segal-localizations}
Let $n\geq0$.
\begin{enumerate}[label=\textup{(\roman*)}]
  \item\ilb{item:nerve-theta-segal-localizations-accessible}
  Both local-object categories $\Seg(\Theta_n)\hookrightarrow\PSh(\Theta_n)$ (\lk{definition.5.3.1}{Definition\nobreakspace 5.3.1\null }) and $\Seg^{\mathrm{red}}(\Delta^{\times n})\hookrightarrow\PSh(\Delta^{\times n})$ (\lk{definition.5.3.3}{Definition\nobreakspace 5.3.3\null }) are accessible reflective localizations of their respective presheaf categories.
  \item\ilb{item:nerve-theta-segal-localizations-reduced}
  An $n$-fold simplicial space $X\in\PSh(\Delta^{\times n})$ belongs to $\Seg^{\mathrm{red}}(\Delta^{\times n})$ if and only if $X$ is a reduced Segal $n$-fold simplicial space in the sense of \lk{definition.1.1.13}{Definition\nobreakspace 1.1.13\null }.
\end{enumerate}
\end{lemma}
\begin{proof}[prf:nerve-theta-segal-localizations]
\emph{Assertion~\lk{section*.479}{\textup{{\textup  {(i)}}\null }}.}
Both $\mathrm{Segal}_{\Theta_n}$ and $\mathrm{Segal}_{\Delta^{\times n}}\cup\mathrm{Glob}_{\Delta^{\times n}}$ are small sets of morphisms in presheaf $\infty$-categories, so \cite[{Theorem~9.5.7.1, \href{https://kerodon.net/tag/06VH}{Tag\nobreakspace 06VH}}]{Lur18} yields the accessible reflective localizations.

\emph{Assertion~\lk{section*.480}{\textup{{\textup  {(ii)}}\null }}.}
By the Yoneda lemma, locality for $\mathrm{Glob}_{\Delta^{\times n}}$ states that for all $1\leq i<n$ and all $m_j\geq0$, the map
\[
  X_{m_1,\ldots,m_{i-1},0,0,\ldots,0}\longrightarrow X_{m_1,\ldots,m_{i-1},0,m_{i+1},\ldots,m_n}
\]
is an equivalence, which is the reduced condition of \lk{definition.1.1.13}{Definition\nobreakspace 1.1.13\null }.
By induction on $n$, locality for the outer and inner Segal maps states that every one-variable simplicial row $W$ of $X$ satisfies $W_m\xrightarrow{\simeq}W_k\times_{W_0}W_{m-k}$ for all $0<k<m$, which by induction on $m$ is equivalent to the Segal condition $W_m\xrightarrow{\simeq}W_1\times_{W_0}\cdots\times_{W_0}W_1$.
\end{proof}

\begin{notation}[The restricted $\Theta_n$-nerve]
\label{not:nerve-theta-nerve}
Let $n\geq0$.
Using the full inclusion $\Theta_n\hookrightarrow\Catn{n}$ of \lk{section*.50}{Proposition\nobreakspace 1.1.21\null \nobreakspace\textup{{\textup  {(i)}}\null }}, define the \emph{restricted $\Theta_n$-nerve} by
\[
  N_{\Theta_n}\colon\Catn{n}\longrightarrow\PSh(\Theta_n),
  \qquad N_{\Theta_n}(D)(u)=\Map(u,D).
\]
\end{notation}

\begin{notation}[Segal reflection and univalent completion]
\label{not:nerve-theta-reflectors}
For $n\geq0$, write
\[
  \Lseg_{\Theta_n}\colon\PSh(\Theta_n)\longrightarrow\Seg(\Theta_n),
  \qquad
  \Lseg_{\Delta^{\times n}}\colon\PSh(\Delta^{\times n})
      \longrightarrow\Seg^{\mathrm{red}}(\Delta^{\times n})
\]
for the localization functors of \lk{lemma.5.3.4}{Lemma\nobreakspace 5.3.4\null }.
Write $\Luniv\colon\Seg(\Theta_n)\to\Catn{n}$ for the left adjoint of $N_{\Theta_n}$ (\lk{proposition.A.3.17}{Proposition\nobreakspace A.3.17\null }).
\end{notation}

\begin{proposition}[$\Seg(\Theta_n)\simeq\Seg^{\mathrm{red}}(\Delta^{\times n})$ along the grid functor]
\label{prop:nerve-precomplete-theta-segal}
For every $n\geq0$, restriction along $\delta_n\colon\Delta^{\times n}\to\Theta_n$ (\lk{construction.5.3.2}{Construction\nobreakspace 5.3.2\null }) induces an equivalence of $\infty$-categories
\[
  \delta_n^*\colon\Seg(\Theta_n)\xrightarrow{\ \simeq\ }\Seg^{\mathrm{red}}(\Delta^{\times n})
\]
(\lk{definition.5.3.1}{Definition\nobreakspace 5.3.1\null }, \lk{definition.5.3.3}{Definition\nobreakspace 5.3.3\null }), with left adjoint $\Lseg_{\Theta_n}\circ(\delta_n)_!$ (\lk{notation.5.3.6}{Notation\nobreakspace 5.3.6\null }).
\end{proposition}
\begin{proof}[prf:nerve-precomplete-theta-segal]
Apply \lk{proposition.A.3.19}{Proposition\nobreakspace A.3.19\null } with $(k,m)=(n,0)$, so $\tau_{n,0}=\delta_n$ by \lk{construction.5.3.2}{Construction\nobreakspace 5.3.2\null }.
The spine equivalences and the binary-partition equivalences of \lk{definition.5.3.1}{Definition\nobreakspace 5.3.1\null } imply each other by iterated pullbacks.
On $\Delta^{\times n}$, the outer and inner generators of \lk{definition.5.3.3}{Definition\nobreakspace 5.3.3\null } express the iterated spine conditions by the same pullback argument, and the globularity generators express constancy after a zero coordinate.
This identifies the restriction equivalence with $\delta_n^*$.
Its left adjoint is $\Lseg_{\Theta_n}\circ(\delta_n)_!$, by the adjunction $(\delta_n)_!\dashv\delta_n^*$ on presheaves and the adjunction of $\Lseg_{\Theta_n}$ with the inclusion $\Seg(\Theta_n)\hookrightarrow\PSh(\Theta_n)$ (\lk{notation.5.3.6}{Notation\nobreakspace 5.3.6\null }).
\end{proof}

\begin{lemma}[Globular sums are molecules]
\label{lem:nerve-globular-molecules}
Let $n\geq0$.
For every $0\leq j<n$ and $v\in\Theta_j$, let $0,1\colon c_0\to\Sigma(v)=([1];v)$ be the inclusions of the two $0$-cells.
For every $0\leq k\leq n$, every $0\leq s\leq n-k$, and every $u\in\Theta_k$, the $s$-fold suspension $\Sigma^s(u)\in\Theta_{k+s}\hookrightarrow\Catn{n}$ (\lk{notation.1.1.12}{Notation\nobreakspace 1.1.12\null }, \lk{proposition.A.3.18}{Proposition\nobreakspace A.3.18\null }) is the underlying category of a $(k+s)$-molecule in $\Mol_{k+s}$, with the following descriptions:
\begin{enumerate}[label=\textup{(\roman*)}]
  \item\ilb{item:nerve-globular-molecules-zero-composites}
  if $1\leq k\leq n$, $s=0$, and $u=([m];u_1,\ldots,u_m)\in\Theta_k$ with $m\geq1$, then its $k$-molecule structure is the iterated $0$-composite $\Sigma u_m\circ_0\cdots\circ_0\Sigma u_1$ with $0$-faces the outer vertices $0,m\colon c_0\inertto u$, and for every $0<r<m$ the binary partition
  \[
    (\{0,\ldots,r\};u_1,\ldots,u_r)\mathop{\amalg}_{c_0}(\{r,\ldots,m\};u_{r+1},\ldots,u_m)\xrightarrow{\ \simeq\ }u
  \]
  is a binary $0$-composite in $\Mol_k$;
  \item\ilb{item:nerve-globular-molecules-suspended-faces}
  if $s\geq1$, then its $(s-1)$-faces are $\partial_{s-1}^\pm\Sigma^s(u)\simeq c_{s-1}$, with inert inclusions
  \[
    \Sigma^{s-1}(0),\,\Sigma^{s-1}(1)\colon c_{s-1}\inertto\Sigma^s(u).
  \]
\end{enumerate}
\end{lemma}
\begin{proof}[prf:nerve-globular-molecules]
First construct a $k$-molecule on each $u\in\Theta_k$ by induction on $k$.
For $k=0$ the only object is $c_0$.
For $k\geq1$, write $u=([m];u_1,\ldots,u_m)$ with $u_i\in\Theta_{k-1}$.
If $m=0$, take the iterated identity extension of $c_0$ (\lk{section*.278}{Theorem\nobreakspace 3.2.3\null \nobreakspace\textup{{\textup  {(iv)}}\null }}).
Suppose $m\geq1$, so each $u_i$ underlies a $(k-1)$-molecule by induction.
By \lk{lemma.4.1.5}{Lemma\nobreakspace 4.1.5\null }, categorical suspension agrees with wreath suspension on objects of $\Theta_{k-1}$ and sends $c_j$ to $c_{j+1}$, so \lk{proposition.4.1.11}{Proposition\nobreakspace 4.1.11\null } equips each wreath factor $\Sigma u_i$ with a $k$-molecule structure whose two $0$-faces are the marked endpoints (\lk{section*.336}{Lemma\nobreakspace 4.1.2\null \nobreakspace\textup{{\textup  {(i)}}\null }}).
The binary partitions of \lk{definition.5.3.1}{Definition\nobreakspace 5.3.1\null } identify the underlying category of $u$ with the string
\[
  \Sigma u_1\amalg_{c_0}\Sigma u_2\amalg_{c_0}\cdots\amalg_{c_0}\Sigma u_m.
\]
Applying $\Luniv\circ\Lseg_{\Theta_k}$ to each partition gives its pushout in $\Catn{k}$.
Gluing consecutive endpoints by $0$-composition (\lk{section*.277}{Theorem\nobreakspace 3.2.3\null \nobreakspace\textup{{\textup  {(iii)}}\null }}) equips $u$ with the iterated $0$-composite $k$-molecule structure $\Sigma u_m\circ_0\cdots\circ_0\Sigma u_1$, whose $0$-faces are the outer vertices $0,m\colon c_0\inertto u$.
All binary partitions give the same mark: because $u$ is gaunt, $\Map(c_k,u)$ is discrete (\lk{proposition.A.3.18}{Proposition\nobreakspace A.3.18\null }), so $0$-composition in $u$ is strictly associative and every parenthesization composes the same string of cells (\lk{section*.50}{Proposition\nobreakspace 1.1.21\null \nobreakspace\textup{{\textup  {(i)}}\null }}).
In particular, for every $0<r<m$, splitting the iterated $0$-composite at $r$ exhibits $(\{0,\ldots,r\};u_1,\ldots,u_r)\amalg_{c_0}(\{r,\ldots,m\};u_{r+1},\ldots,u_m)\xrightarrow{\simeq}u$ as the binary $0$-composite $(\Sigma u_m\circ_0\cdots\circ_0\Sigma u_{r+1})\circ_0(\Sigma u_r\circ_0\cdots\circ_0\Sigma u_1)$ in $\Mol_k$, proving \lk{section*.483}{\textup{{\textup  {(i)}}\null }}.

For $s\geq1$, categorical suspension agrees with wreath suspension on globular sums and sends $c_j$ to $c_{j+1}$ (\lk{lemma.4.1.5}{Lemma\nobreakspace 4.1.5\null }), so $s$-fold application of \lk{proposition.4.1.11}{Proposition\nobreakspace 4.1.11\null } to the molecule $u\in\Mol_k$ gives $\Sigma^s u\in\Mol_{k+s}$.
By the same proposition, $\partial_{s-1}^\pm\Sigma^s u\simeq\Sigma^{s-1}\partial_0^\pm(\Sigma u)$, and the $0$-faces of $\Sigma u$ are its marked endpoints $0,1\colon c_0\inertto\Sigma u$ (\lk{section*.336}{Lemma\nobreakspace 4.1.2\null \nobreakspace\textup{{\textup  {(i)}}\null }}); hence the $(s-1)$-faces of $\Sigma^s u$ are $\Sigma^{s-1}(0),\Sigma^{s-1}(1)\colon c_{s-1}\inertto\Sigma^s u$, proving \lk{section*.484}{\textup{{\textup  {(ii)}}\null }}.
\end{proof}

\begin{definition}[Active and inert morphisms in $\Theta_n$]
\label{def:mocc-theta-active-inert}
Recall from \lk{notation.1.1.12}{Notation\nobreakspace 1.1.12\null } that Joyal's category $\Theta_n$ satisfies $\Theta_0=\{\bullet\}$ and $\Theta_n=\Delta\wr\Theta_{n-1}$ for $n\geq1$.
We use the active and inert classes of \cite[{Example~3.5}]{CH21}.
An object of $\Theta_n$ ($n\geq1$) has the form $T=[m](T_1,\dots,T_m)$ ($m\geq0$, $T_r\in\Theta_{n-1}$), and a morphism $f=(\phi;\{f_{r,s}\})\colon[m](T_1,\dots,T_m)\to[k](U_1,\dots,U_k)$ consists of $\phi\colon[m]\to[k]$ in $\Delta$ and $f_{r,s}\colon T_r\to U_s$ in $\Theta_{n-1}$ for $1\leq r\leq m$ and $\phi(r-1)<s\leq\phi(r)$.

For $n=0$, call the unique identity morphism of $\{\bullet\}$ both \emph{$\Theta_0$-active} and \emph{$\Theta_0$-inert}.
For $n\geq1$, recursively call $f=(\phi;\{f_{r,s}\})$:
\begin{enumerate}[label=\textup{(\arabic*)}]
  \item\ilb{item:mocc-theta-active-inert-active} \emph{$\Theta_n$-active} if $\phi\in\Delta^{\Act}$ and every $f_{r,s}$ is $\Theta_{n-1}$-active;
  \item\ilb{item:mocc-theta-active-inert-inert} \emph{$\Theta_n$-inert} if $\phi\in\Delta^{\Inert}$, that is, $\phi(r)=t+r$ for some $t\geq0$ and all $0\leq r\leq m$, and every $f_{r,t+r}$ is $\Theta_{n-1}$-inert.
\end{enumerate}
\end{definition}

\begin{definition}[Globular molecules]
\label{def:mocc-globular-molecules}
Let $n\geq0$.
An $n$-molecule is \emph{globular} if it lies in the smallest class of objects of $\Mol_n$ containing the globes $c_k$ ($0\leq k\leq n$, identity-extended to dimension~$n$) and closed under binary compositions $Q\circ_i P$ along globes $c_i$ ($0\leq i<n$).
\end{definition}

\begin{lemma}[Active--inert factorization in $\Theta_n$]
\label{lem:mocc-globular-theta}
For every $n\geq0$, every morphism in $\Theta_n$ factors uniquely as a $\Theta_n$-active morphism followed by a $\Theta_n$-inert morphism (\lk{definition.5.3.9}{Definition\nobreakspace 5.3.9\null }).
\end{lemma}
\begin{proof}[prf:mocc-globular-theta]
We induct on $n\geq0$.
The base case $\Theta_0=\{\bullet\}$ has only the identity morphism.
For $n\geq1$, let $f=(\phi;\{f_{r,s}\})\colon T=[m](T_1,\dots,T_m)\to U=[k](U_1,\dots,U_k)$ in $\Theta_n$.
By \lk{proposition.1.3.9}{Proposition\nobreakspace 1.3.9\null }, $\phi\colon[m]\to[k]$ factors uniquely in $\Delta$ as $[m]\xactto[\alpha]{}[l]\xinertto[\iota]{}[k]$ with $\alpha(0)=0$, $\alpha(m)=l$, and $\iota(j)=t+j$ for a unique $0\leq t\leq k-l$.
Because $\alpha$ is monotone with $\alpha(0)=0$ and $\alpha(m)=l$, each $j\in\{1,\dots,l\}$ lies in a unique interval $(\alpha(r(j)-1),\alpha(r(j))]$, and the pairs $(r,s)$ with $\phi(r-1)<s\leq\phi(r)$ are $(r(j),t+j)$ for $1\leq j\leq l$.
By the induction hypothesis, each $f_{r(j),t+j}\colon T_{r(j)}\to U_{t+j}$ factors uniquely in $\Theta_{n-1}$ as $T_{r(j)}\xactto[a_j]V_j\xinertto[i_j]U_{t+j}$, yielding the factorization
\[
  T\xactto[(\alpha;\{a_j\})]{}[l](V_1,\dots,V_l)\xinertto[(\iota;\{i_j\})]U
\]
into a $\Theta_n$-active morphism followed by a $\Theta_n$-inert morphism.
Conversely, composing a $\Theta_n$-active morphism $(\alpha';\{a'_j\})$ with a $\Theta_n$-inert morphism $(\iota';\{i'_j\})$ yields $\phi=\iota'\circ\alpha'$ and $f_{r(j),t'+j}=i'_j\circ a'_j$, so uniqueness in $\Delta$ and $\Theta_{n-1}$ gives uniqueness of the factorization in $\Theta_n$.
\end{proof}

\begin{lemma}[Marks and faces of globular sums]
\label{lem:nerve-globular-marks}
Let $n\geq0$, let $T\in\Theta_n$, and let $q_T\colon c_n\actto T$ be the mark of the $n$-molecule $T$ (\lk{lemma.5.3.8}{Lemma\nobreakspace 5.3.8\null }).
For $n\geq1$, write $T=[m](T_1,\dots,T_m)$.
\begin{enumerate}[label=\textup{(\roman*)}]
  \item\ilb{item:nerve-globular-marks-mark}
  The mark $q_T$ is the unique $\Theta_n$-active morphism $c_n\to T$ (\lk{definition.5.3.9}{Definition\nobreakspace 5.3.9\null }).
  For $n\geq1$, it is the morphism
  \[
    q_T\colon[1](c_{n-1})\longrightarrow[m](T_1,\dots,T_m),
    \quad\ 0\longmapsto0,\quad 1\longmapsto m,\quad (q_T)_{1,r}=q_{T_r}\quad(1\leq r\leq m).
  \]
  \item\ilb{item:nerve-globular-marks-faces}
  For $0<i<n$ and $\epsilon\in\{-,+\}$, the molecules $\partial_{i-1}^\epsilon T_1,\dots,\partial_{i-1}^\epsilon T_m$ lie in $\Theta_{i-1}$, and
  \[
    \partial_i^\epsilon T\simeq[m]\bigl(\partial_{i-1}^\epsilon T_1,\dots,\partial_{i-1}^\epsilon T_m\bigr)
    \qquad\text{in }\Mol_i.
  \]
\end{enumerate}
\end{lemma}
\begin{proof}[prf:nerve-globular-marks]
We induct on $n$.
For $n=0$, $T=c_0$ and $q_T=\id_{c_0}$ (\lk{lemma.3.1.18}{Lemma\nobreakspace 3.1.18\null }).
Let $n\geq1$.

\emph{Assertion~\lk{section*.489}{\textup{{\textup  {(i)}}\null }}.}
For $m=0$, $q_T$ is the unique morphism $c_n\to[0]()$.
Let $m\geq1$.
By \lk{section*.483}{Lemma\nobreakspace 5.3.8\null \nobreakspace\textup{{\textup  {(i)}}\null }} and \lk{section*.277}{Theorem\nobreakspace 3.2.3\null \nobreakspace\textup{{\textup  {(iii)}}\null }}, $q_T$ is the $0$-composite in $T$ of the cells $\Sigma q_{T_1},\dots,\Sigma q_{T_m}$, and it sends $0,1$ to $0,m$.
For $1\leq r\leq m$, let $\rho_r\colon T\to[1](T_r)$ be the morphism with
\[
  j\longmapsto0\quad(j<r),\qquad
  j\longmapsto1\quad(j\geq r),\qquad
  (\rho_r)_{r,1}=\id_{T_r}.
\]
Then $(\rho_r\circ q_T)_{1,1}=(q_T)_{1,r}$.
The morphism $\rho_r$ restricts to the identity on $\Sigma T_r$ and factors through $c_0$ on $\Sigma T_s$ for $s\neq r$.
Thus $\rho_r\circ q_T$ is the $0$-composite of $\Sigma q_{T_r}$ with iterated identities, and $\rho_r\circ q_T=\Sigma q_{T_r}$ by the unit laws (\lk{section*.66}{Proposition\nobreakspace 1.1.28\null \nobreakspace\textup{{\textup  {(iii)}}\null }\nobreakspace\textup{{\textup  {(d)}}\null }}).
Hence $(q_T)_{1,r}=q_{T_r}$.

A morphism $[1](c_{n-1})\to T$ is $\Theta_n$-active if and only if it sends $0,1$ to $0,m$ and its components are $\Theta_{n-1}$-active (\lk{section*.113}{Proposition\nobreakspace 1.3.9\null \nobreakspace\textup{{\textup  {(i)}}\null }}, \lk{section*.486}{Definition\nobreakspace 5.3.9\null \nobreakspace\textup{{\textup  {(1)}}\null }}).
By induction, $q_{T_r}$ is the unique $\Theta_{n-1}$-active morphism $c_{n-1}\to T_r$.
Hence $q_T$ is the unique $\Theta_n$-active morphism $c_n\to T$.

\emph{Assertion~\lk{section*.490}{\textup{{\textup  {(ii)}}\null }}.}
The molecules $\partial_{i-1}^\epsilon T_r$ lie in $\Theta_{i-1}$ by \lk{lemma.3.1.18}{Lemma\nobreakspace 3.1.18\null } for $i=1$ and by induction for $i\geq2$.
For $m=0$, both sides of the formula are identity extensions of $c_0$ (\lk{section*.309}{Lemma\nobreakspace 3.4.1\null \nobreakspace\textup{{\textup  {(i)}}\null }}).
For $m\geq1$, \lk{section*.312}{Lemma\nobreakspace 3.4.1\null \nobreakspace\textup{{\textup  {(iii)}}\null }\nobreakspace\textup{{\textup  {(a)}}\null }} and \lk{proposition.4.1.11}{Proposition\nobreakspace 4.1.11\null } give
\[
  \partial_i^\epsilon T
  \simeq\partial_i^\epsilon(\Sigma T_m)\circ_0\cdots\circ_0\partial_i^\epsilon(\Sigma T_1)
  \simeq\Sigma(\partial_{i-1}^\epsilon T_m)\circ_0\cdots\circ_0\Sigma(\partial_{i-1}^\epsilon T_1),
\]
and the right-hand side is $[m](\partial_{i-1}^\epsilon T_1,\dots,\partial_{i-1}^\epsilon T_m)$ by \lk{section*.483}{Lemma\nobreakspace 5.3.8\null \nobreakspace\textup{{\textup  {(i)}}\null }}.
\end{proof}

\begin{proposition}[Globular molecules are $\Theta_n^{\Act}$]
\label{prop:mocc-globular-molecules-theta-act}
For every $n\geq0$, under the rigid embedding $\Theta_n\hookrightarrow\Catn{n}$ (\lk{proposition.A.3.17}{Proposition\nobreakspace A.3.17\null }, \lk{proposition.A.3.18}{Proposition\nobreakspace A.3.18\null }), every $T\in\Theta_n$ is a globular $n$-molecule (\lk{definition.5.3.10}{Definition\nobreakspace 5.3.10\null }) with a unique $\Theta_n$-active mark $q_T\colon c_n\actto T$, and $T\mapsto(T,q_T)$ defines an equivalence from $\Theta_n^{\Act}$ onto the full subcategory of $\Mol_n$ on globular $n$-molecules.
\end{proposition}
\begin{proof}[prf:mocc-globular-molecules-theta-act]
We induct on $n$.
For $n=0$, both categories are trivial (\lk{lemma.3.1.18}{Lemma\nobreakspace 3.1.18\null }).
Let $n\geq1$.

\emph{Step~1: every $T\in\Theta_n$ is globular with unique $\Theta_n$-active mark $q_T$.}
The mark is computed in \lk{section*.489}{Lemma\nobreakspace 5.3.12\null \nobreakspace\textup{{\textup  {(i)}}\null }}.
Suspension sends $c_k$ to $c_{k+1}$, commutes with identity extension, and turns composition along $c_i$ into composition along $c_{i+1}$ (\lk{lemma.4.1.5}{Lemma\nobreakspace 4.1.5\null }, \lk{proposition.4.1.11}{Proposition\nobreakspace 4.1.11\null }).
It therefore carries globular $(n-1)$-molecules to globular $n$-molecules.
Let $T=[m](T_1,\dots,T_m)$.
For $m=0$, $T$ is the identity extension of $c_0$.
For $m\geq1$, $T$ is the iterated composite along $c_0$ of $\Sigma T_1,\dots,\Sigma T_m$ (\lk{section*.483}{Lemma\nobreakspace 5.3.8\null \nobreakspace\textup{{\textup  {(i)}}\null }}), which are globular by induction.

\emph{Step~2: every globular $n$-molecule is equivalent to $(T,q_T)$ for some $T\in\Theta_n$.}
The identity extension of $c_k$ to dimension $n$ is $[0]()$ for $k=0$, and the suspension of the identity extension of $c_{k-1}$ to dimension $n-1$ for $k\geq1$.
By induction, it has the form $(T,q_T)$.
It remains to show that the molecules of this form are closed under binary composition along $c_i$ for $0\leq i<n$.
Let $P=[m](P_1,\dots,P_m)$ and $Q=[k](Q_1,\dots,Q_k)$ with $\partial_i^+P\simeq c_i\simeq\partial_i^-Q$ in $\Mol_i$.
\begin{enumerate}[label=\textup{(\alph*)}]
  \item If $i=0$, then $Q\circ_0P\simeq[m+k](P_1,\dots,P_m,Q_1,\dots,Q_k)$, by \lk{section*.483}{Lemma\nobreakspace 5.3.8\null \nobreakspace\textup{{\textup  {(i)}}\null }} for $m,k\geq1$ and by the unit laws for $m=0$ or $k=0$.
  \item If $i\geq1$, then $\partial_i^+P$ has $m+1$ objects and $\partial_i^-Q$ has $k+1$ objects (\lk{section*.490}{Lemma\nobreakspace 5.3.12\null \nobreakspace\textup{{\textup  {(ii)}}\null }}), whereas $c_i=[1](c_{i-1})$ has two.
  Hence $m=k=1$, so $P=\Sigma P_1$ and $Q=\Sigma Q_1$.
  Suspension is fully faithful on $\Mol_{i-1}$ (\lk{proposition.4.1.12}{Proposition\nobreakspace 4.1.12\null }), so the gluing of $P$ and $Q$ along $c_i$ is the suspension of a gluing of $P_1$ and $Q_1$ along $c_{i-1}$.
  By \lk{proposition.4.1.11}{Proposition\nobreakspace 4.1.11\null } and induction, $Q\circ_iP\simeq\Sigma(Q_1\circ_{i-1}P_1)$ with $Q_1\circ_{i-1}P_1\in\Theta_{n-1}$.
\end{enumerate}

\emph{Step~3: the functor $T\mapsto(T,q_T)$ is fully faithful on $\Theta_n^{\Act}$.}
Let $T=[m](T_1,\dots,T_m)$ and $U=[k](U_1,\dots,U_k)$.
Since $\Theta_n\hookrightarrow\Catn{n}$ is fully faithful (\lk{proposition.A.3.17}{Proposition\nobreakspace A.3.17\null }, \lk{proposition.A.3.18}{Proposition\nobreakspace A.3.18\null }), the space of maps $(T,q_T)\to(U,q_U)$ in $\Mol_n$ is the set of morphisms $f=(\phi;\{f_{r,s}\})\colon T\to U$ of $\Theta_n$ with $f\circ q_T=q_U$ (\lk{definition.3.1.1}{Definition\nobreakspace 3.1.1\null }).
By \lk{section*.489}{Lemma\nobreakspace 5.3.12\null \nobreakspace\textup{{\textup  {(i)}}\null }}, this equation says that
\[
  \phi(0)=0,\qquad \phi(m)=k,\qquad
  f_{r,s}\circ q_{T_r}=q_{U_s}\quad\bigl(1\leq r\leq m,\ \phi(r-1)<s\leq\phi(r)\bigr).
\]
By induction, $f_{r,s}\circ q_{T_r}=q_{U_s}$ if and only if $f_{r,s}$ is $\Theta_{n-1}$-active.
Hence $f\circ q_T=q_U$ if and only if $f$ is $\Theta_n$-active (\lk{section*.486}{Definition\nobreakspace 5.3.9\null \nobreakspace\textup{{\textup  {(1)}}\null }}).
\end{proof}

\begin{lemma}[$\Theta_n$-Inert morphisms are inert in $\Catn{n}$]
\label{lem:mocc-theta-inert-computad}
For every $n\geq0$, every $\Theta_n$-inert morphism (\lk{definition.5.3.9}{Definition\nobreakspace 5.3.9\null }) realizes a computad map and is therefore inert in $\Catn{n}$.
\end{lemma}
\begin{proof}[prf:mocc-theta-inert-computad]
For $n=0$, the unique morphism of $\{\bullet\}$ is the identity, hence inert.
For $n\geq1$, the computad of $T=[m](T_1,\dots,T_m)$ has
\[
  \Gen_0(T)\simeq\{0,\dots,m\},
  \qquad
  \Gen_k(T)\simeq\coprod_{r=1}^m\Gen_{k-1}(T_r)\quad(1\leq k\leq n).
\]
For $m=0$ this is the computad of $c_0$.
For $m\geq1$, $\Gen(T)$ is obtained from $\Gen(\Sigma T_1),\dots,\Gen(\Sigma T_m)$ by identifying successive endpoints (\lk{section*.483}{Lemma\nobreakspace 5.3.8\null \nobreakspace\textup{{\textup  {(i)}}\null }}, \lk{section*.277}{Theorem\nobreakspace 3.2.3\null \nobreakspace\textup{{\textup  {(iii)}}\null }}, \lk{lemma.2.1.7}{Lemma\nobreakspace 2.1.7\null }), and suspension shifts generators by one degree (\lk{proposition.4.1.10}{Proposition\nobreakspace 4.1.10\null }).
By induction on $n$, every $\Theta_n$-inert morphism sends generators to generators preserving attaching maps and hence realizes a computad map.
By \lk{theorem.2.6.2}{Theorem\nobreakspace 2.6.2\null }, every realization of a computad map is inert in $\Catn{n}$.
\end{proof}

\begin{lemma}[Factorizations between globular molecules stay globular]
\label{lem:mocc-globular-factorizations}
Let $n\geq0$.
For every functor $f\colon T\to U$ in $\Catn{n}$ between globular $n$-molecules (\lk{proposition.5.3.13}{Proposition\nobreakspace 5.3.13\null }), its active--inert factorization in $\Catn{n}$ coincides with its $\Theta_n$-active/inert factorization (\lk{lemma.5.3.11}{Lemma\nobreakspace 5.3.11\null }) and factors through a globular $n$-molecule.
In particular, for every globular $n$-molecule $Y$ and every $n$-cell $x\colon c_n\to Y$, the intrinsic support of $x$ is a globular $n$-molecule whose support map is the $\Theta_n$-inert factor of $x$.
\end{lemma}
\begin{proof}[prf:mocc-globular-factorizations]
Let $f\colon T\to U$ be a functor between globular $n$-molecules.
By full faithfulness of $\Theta_n\hookrightarrow\Catn{n}$ (\lk{proposition.A.3.17}{Proposition\nobreakspace A.3.17\null }, \lk{proposition.A.3.18}{Proposition\nobreakspace A.3.18\null }) and \lk{lemma.5.3.11}{Lemma\nobreakspace 5.3.11\null }, $f$ factors in $\Theta_n$ as $T\xactto[a]V\xinertto[j]U$ with $a$ $\Theta_n$-active and $j$ $\Theta_n$-inert.
By \lk{proposition.5.3.13}{Proposition\nobreakspace 5.3.13\null }, $a\circ q_T=q_V$ for the active marks $q_T$ and $q_V$, so $a$ is active in $\Catn{n}$ (\lk{section*.86}{Proposition\nobreakspace 1.2.15\null \nobreakspace\textup{{\textup  {(iv)}}\null }}).
By \lk{lemma.5.3.14}{Lemma\nobreakspace 5.3.14\null }, $j$ is inert in $\Catn{n}$.
Hence $T\xactto[a]V\xinertto[j]U$ is the active--inert factorization of $f$ in $\Catn{n}$ by \lk{section*.88}{Proposition\nobreakspace 1.2.15\null \nobreakspace\textup{{\textup  {(vi)}}\null }}.
Taking $T=c_n$ identifies the intrinsic support of every $n$-cell $x\colon c_n\to Y$.
\end{proof}

\begin{corollary}[Berger's active--inert classes on $\Theta_n$ are the restrictions of $\Act$ and $\Inert$]
\label{cor:mocc-theta-active-inert}
Let $n\geq0$, and regard $\Theta_n\hookrightarrow\Catn{n}$ via the fully faithful rigid embedding (\lk{proposition.A.3.17}{Proposition\nobreakspace A.3.17\null }, \lk{proposition.A.3.18}{Proposition\nobreakspace A.3.18\null }).
For every morphism $f\colon T\to U$ in $\Theta_n$, with active and inert classes as in \lk{definition.5.3.9}{Definition\nobreakspace 5.3.9\null }:
\begin{enumerate}[label=\textup{(\roman*)}]
  \item\ilb{item:mocc-theta-active-inert-act-equiv}
    $f$ is $\Theta_n$-active (\lk{section*.486}{Definition\nobreakspace 5.3.9\null \nobreakspace\textup{{\textup  {(1)}}\null }}) if and only if $f$ is active in $\Catn{n}$ (\lk{definition.1.2.13}{Definition\nobreakspace 1.2.13\null });
  \item\ilb{item:mocc-theta-active-inert-inert-equiv}
    $f$ is $\Theta_n$-inert (\lk{section*.487}{Definition\nobreakspace 5.3.9\null \nobreakspace\textup{{\textup  {(2)}}\null }}) if and only if $f$ is inert in $\Catn{n}$ (\lk{definition.1.2.11}{Definition\nobreakspace 1.2.11\null }).
\end{enumerate}
In particular, Berger's active--inert factorization system on $\Theta_n$ (\lk{lemma.5.3.11}{Lemma\nobreakspace 5.3.11\null }, \cite[{Example~3.5}]{CH21}) is the restriction of the active--inert orthogonal factorization system on $\Catn{n}$ (\lk{proposition.1.2.15}{Proposition\nobreakspace 1.2.15\null }).
\end{corollary}
\begin{proof}[prf:mocc-theta-active-inert]
Every isomorphism in $\Theta_n$ is an identity: for $n=0$ this is trivial, and for $n\geq1$ an isomorphism $(\phi;\{f_{r,s}\})\colon[m](T_1,\dots,T_m)\to[k](U_1,\dots,U_k)$ in $\Theta_n=\Delta\wr\Theta_{n-1}$ has $\phi\colon[m]\to[k]$ an isomorphism in $\Delta$, hence $m=k$ and $\phi=\id_{[m]}$, and each $f_{r,r}\colon T_r\to U_r$ an isomorphism in $\Theta_{n-1}$, hence $T_r=U_r$ and $f_{r,r}=\id_{T_r}$ by induction.

Now let $f\colon T\to U$ be a morphism in $\Theta_n$, and let $T\xactto[a]V\xinertto[j]U$ be its $\Theta_n$-active/inert factorization (\lk{lemma.5.3.11}{Lemma\nobreakspace 5.3.11\null }).
By \lk{lemma.5.3.15}{Lemma\nobreakspace 5.3.15\null }, this factorization is also the active--inert factorization of $f$ in $\Catn{n}$.
If $f$ is $\Theta_n$-active, then $f=a$ is active in $\Catn{n}$, and if $f$ is $\Theta_n$-inert, then $f=j$ is inert in $\Catn{n}$.
Conversely, if $f$ is active in $\Catn{n}$, then $T\xactto[f]U\xinertto[\id_U]U$ is also an active--inert factorization of $f$ in $\Catn{n}$, so $j\colon V\to U$ is an equivalence in $\Catn{n}$ (\lk{section*.88}{Proposition\nobreakspace 1.2.15\null \nobreakspace\textup{{\textup  {(vi)}}\null }}); since $\Theta_n\hookrightarrow\Catn{n}$ is fully faithful (\lk{proposition.A.3.17}{Proposition\nobreakspace A.3.17\null }, \lk{proposition.A.3.18}{Proposition\nobreakspace A.3.18\null }), $j$ is an isomorphism in $\Theta_n$, hence $j=\id_U$ and $f=a$ is $\Theta_n$-active.
Dually, if $f$ is inert in $\Catn{n}$, then $T\xactto[\id_T]T\xinertto[f]U$ is also an active--inert factorization of $f$ in $\Catn{n}$, so $a\colon T\to V$ is an equivalence in $\Catn{n}$, hence an isomorphism in $\Theta_n$, giving $a=\id_T$ and $f=j$ is $\Theta_n$-inert.
\end{proof}

\begin{notation}[The globular inclusion]
\label{not:nerve-globular-inclusion}
Let $n\geq0$.
By \lk{lemma.5.3.8}{Lemma\nobreakspace 5.3.8\null } at $k=n$ and $s=0$, together with \lk{definition.5.1.1}{Definition\nobreakspace 5.1.1\null } and \lk{proposition.A.3.18}{Proposition\nobreakspace A.3.18\null }, the embedding $\Theta_n\hookrightarrow\Catn{n}$ factors through a full inclusion
\[
  j_{\Theta}\colon\Theta_n\hookrightarrow\underline{\Mol}_n.
\]
\end{notation}

\begin{lemma}[Restriction to $\Theta_n$ preserves Segal presheaves]
\label{lem:nerve-globular-segal-restriction}
Let $n\geq0$, and let $j_{\Theta}\colon\Theta_n\hookrightarrow\underline{\Mol}_n$ be the full inclusion (\lk{notation.5.3.17}{Notation\nobreakspace 5.3.17\null }).
For every generator of $\mathrm{Segal}_{\Theta_n}$ (\lk{definition.5.3.1}{Definition\nobreakspace 5.3.1\null }), the underlying square in $\Theta_n\hookrightarrow\underline{\Mol}_n$ is a binary composite cocone in $\underline{\Mol}_n$ (\lk{definition.5.1.3}{Definition\nobreakspace 5.1.3\null }).
Consequently, $j_{\Theta}^*\colon\PSh(\underline{\Mol}_n)\to\PSh(\Theta_n)$ carries $\Seg(\underline{\Mol}_n)$ into $\Seg(\Theta_n)$.
\end{lemma}
\begin{proof}[prf:nerve-globular-segal-restriction]
Consider a generator of $\mathrm{Segal}_{\Theta_n}$ (\lk{definition.5.3.1}{Definition\nobreakspace 5.3.1\null }) indexed by $0\leq s<n$, $0<k<m$, and $u_1,\ldots,u_m\in\Theta_{n-s-1}$.
The binary partition of $u=([m];u_1,\ldots,u_m)\in\Theta_{n-s}$ at $k$ is a binary $0$-composite cocone in $\underline{\Mol}_{n-s}$ (\lk{section*.483}{Lemma\nobreakspace 5.3.8\null \nobreakspace\textup{{\textup  {(i)}}\null }}).
Applying $\Sigma^s$ raises its composition direction to $s$ (\lk{lemma.4.1.5}{Lemma\nobreakspace 4.1.5\null }, \lk{proposition.4.1.11}{Proposition\nobreakspace 4.1.11\null }), so the underlying square of the generator is a binary $s$-composite cocone in $\underline{\Mol}_n$ (\lk{definition.5.1.3}{Definition\nobreakspace 5.1.3\null }).
Now let $F\in\Seg(\underline{\Mol}_n)$.
By \lk{theorem.5.1.9}{Theorem\nobreakspace 5.1.9\null }, $F$ sends every binary composite cocone to a pullback square in $\Spa$.
By the Yoneda lemma, this means that $j_{\Theta}^*F$ is local with respect to every generator in $\mathrm{Segal}_{\Theta_n}$, so $j_{\Theta}^*F\in\Seg(\Theta_n)$ (\lk{definition.5.3.1}{Definition\nobreakspace 5.3.1\null }).
\end{proof}

\begin{lemma}[Restriction to a lower $\Theta_k$ preserves Segal colimits]
\label{lem:nerve-theta-lower-restriction-joint}
Let $0\leq k\leq n$, let $j_k\colon\Theta_k\hookrightarrow\Theta_n$ be the inclusion (\lk{notation.1.1.12}{Notation\nobreakspace 1.1.12\null }), and let $j_k^*\colon\PSh(\Theta_n)\to\PSh(\Theta_k)$ be restriction.
\begin{enumerate}[label=\textup{(\roman*)}]
  \item\ilb{item:nerve-theta-lower-restriction-joint-free-pushout}
    For every generator of $\mathrm{Segal}_{\Theta_n}$ (\lk{definition.5.3.1}{Definition\nobreakspace 5.3.1\null }), with underlying square $u'\leftarrow c_s\rightarrow u''$, $u',u''\to u$ in $\Theta_n\subseteq\Catn{n}$, there is a pushout square $\Gamma$ in $\Cpd_n$ with $\Free\Gamma$ equivalent to that square.
    For every $0\leq k\leq n$, the truncated square $\Gamma_{\leq k}$ is a pushout in $\Cpd_k$, and applying $(-)_{\leq k}\colon\Catn{n}\to\Catn{k}$ to the underlying square gives a square naturally equivalent to $\Free(\Gamma_{\leq k})$; in particular it is a pushout in $\Catn{k}$.
  \item\ilb{item:nerve-theta-lower-restriction-joint-representables}
    There is an equivalence $j_k^*\yo_{\Theta_n}(u)\simeq N_{\Theta_k}(u_{\leq k})$, natural in $u\in\Theta_n$.
  \item\ilb{item:nerve-theta-lower-restriction-joint-colimits}
    Suppose that $k=n$, or that $N_{\Theta_k}\circ\Free\colon\Cpd_k\to\Seg(\Theta_k)$ carries pushout squares of $\Cpd_k$ to pushout squares of $\Seg(\Theta_k)$.
    Then $\Lseg_{\Theta_k}(j_k^*f)$ is an equivalence for every $f\in S_{\Theta_n}$; the functor $j_k^*$ carries $\Seg(\Theta_n)$ into $\Seg(\Theta_k)$; and the restricted functor $j_k^*\colon\Seg(\Theta_n)\to\Seg(\Theta_k)$ preserves small colimits.
\end{enumerate}
\end{lemma}
\begin{proof}[prf:nerve-theta-lower-restriction-joint]
\emph{Assertion~\lk{section*.499}{\textup{{\textup  {(i)}}\null }}.}
Fix the generator indexed by $0\leq s<n$, $0<r<m$ and $u_1,\ldots,u_m\in\Theta_{n-s-1}$, so that $u=\Sigma^s([m];u_1,\ldots,u_m)$, $u'=\Sigma^s(\{0,\ldots,r\};u_1,\ldots,u_r)$ and $u''=\Sigma^s(\{r,\ldots,m\};u_{r+1},\ldots,u_m)$.
By \lk{lemma.5.3.18}{Lemma\nobreakspace 5.3.18\null }, the underlying square is a binary $s$-composite cocone in $\underline{\Mol}_n$ (\lk{definition.5.1.3}{Definition\nobreakspace 5.1.3\null }), with $c_s$ the common $s$-face.
By \lk{section*.277}{Theorem\nobreakspace 3.2.3\null \nobreakspace\textup{{\textup  {(iii)}}\null }}, its legs are inert, and the induced map $\Gen(u')\amalg_{\Gen(c_s)}\Gen(u'')\to\Gen(u)$ is an equivalence.
Inert functors between free categories are free functors of computad maps (\lk{theorem.2.6.2}{Theorem\nobreakspace 2.6.2\null }), so the square is $\Free\Gamma$ for a square $\Gamma$ of computads, which is a pushout because its comparison map is the equivalence just displayed (\lk{lemma.2.1.7}{Lemma\nobreakspace 2.1.7\null }).
The truncation $(-)_{\leq k}\colon\Cpd_n\to\Cpd_k$ is a left adjoint (\lk{lemma.2.1.7}{Lemma\nobreakspace 2.1.7\null }), so $\Gamma_{\leq k}$ is a pushout in $\Cpd_k$.
The natural equivalence $(\Free X)_{\leq k}\simeq\Free(X_{\leq k})$ of \lk{corollary.2.4.1}{Corollary\nobreakspace 2.4.1\null } identifies the truncated square with $\Free(\Gamma_{\leq k})$, and $\Free\colon\Cpd_k\to\Catn{k}$ preserves pushouts (\lk{lemma.2.1.7}{Lemma\nobreakspace 2.1.7\null }).

\emph{Assertion~\lk{section*.500}{\textup{{\textup  {(ii)}}\null }}.}
For $v\in\Theta_k$, the full inclusions $\Theta_k\subseteq\Catn{k}$ and $\Theta_n\subseteq\Catn{n}$ (\lk{section*.50}{Proposition\nobreakspace 1.1.21\null \nobreakspace\textup{{\textup  {(i)}}\null }}), their compatibility with $\iota_{k,n}$ (\lk{section*.55}{Proposition\nobreakspace 1.1.24\null \nobreakspace\textup{{\textup  {(ii)}}\null }}), and the adjunction $\iota_{k,n}\dashv(-)_{\leq k}$ (\lk{section*.54}{Proposition\nobreakspace 1.1.24\null \nobreakspace\textup{{\textup  {(i)}}\null }}) give
\[
  (j_k^*\yo_{\Theta_n}u)(v)=\Map_{\Theta_n}(v,u)\simeq\Map_{\Catn{n}}(\iota_{k,n}v,u)\simeq\Map_{\Catn{k}}(v,u_{\leq k})=N_{\Theta_k}(u_{\leq k})(v),
\]
naturally in $u$ and $v$ (\lk{notation.5.3.5}{Notation\nobreakspace 5.3.5\null }).

\emph{Assertion~\lk{section*.501}{\textup{{\textup  {(iii)}}\null }}.}
Let $W$ be the class of maps $f$ in $\PSh(\Theta_n)$ for which $\Lseg_{\Theta_k}(j_k^*f)$ is an equivalence (\lk{notation.5.3.6}{Notation\nobreakspace 5.3.6\null }).
Since $\Lseg_{\Theta_k}\circ j_k^*$ preserves small colimits, $W$ contains the equivalences, satisfies two-out-of-three, and is closed under pushouts and small colimits in $\Fun([1],\PSh(\Theta_n))$; that is, $W$ is strongly saturated.
We show that $W$ contains $\mathrm{Segal}_{\Theta_n}$.
If $k=n$, then $j_n=\id$ and the generators are $\Lseg_{\Theta_n}$-equivalences by definition (\lk{definition.5.3.1}{Definition\nobreakspace 5.3.1\null }, \lk{section*.479}{Lemma\nobreakspace 5.3.4\null \nobreakspace\textup{{\textup  {(i)}}\null }}).
If $k<n$, let $\sigma$ be the generator of~\lk{section*.499}{\textup{{\textup  {(i)}}\null }}.
Since $j_k^*$ preserves colimits of presheaves, \lk{section*.500}{\textup{{\textup  {(ii)}}\null }} identifies $j_k^*\sigma$ with the map
\[
  N_{\Theta_k}(u'_{\leq k})\mathop{\amalg}^{\PSh}_{N_{\Theta_k}((c_s)_{\leq k})}N_{\Theta_k}(u''_{\leq k})\longrightarrow N_{\Theta_k}(u_{\leq k}),
\]
whose four corners lie in $\Seg(\Theta_k)$ (\lk{proposition.A.3.17}{Proposition\nobreakspace A.3.17\null }).
Its image under $\Lseg_{\Theta_k}$ is therefore the comparison map from the pushout in $\Seg(\Theta_k)$ of $N_{\Theta_k}\Free$ of the span of $\Gamma_{\leq k}$ to $N_{\Theta_k}\Free$ of its pushout, by~\lk{section*.499}{\textup{{\textup  {(i)}}\null }}; this is an equivalence by hypothesis.
Hence $W$ contains $S_{\Theta_n}$, the strongly saturated class generated by $\mathrm{Segal}_{\Theta_n}$, which is the first claim.

For $D\in\Seg(\Theta_n)$ and a generator $\sigma'\in\mathrm{Segal}_{\Theta_k}$, left Kan extension $(j_k)_!$ preserves colimits and representables, so it carries $\sigma'$ to the generator of $\mathrm{Segal}_{\Theta_n}$ with the same indices, $\Theta_{k-s-1}\subseteq\Theta_{n-s-1}$; the adjunction $(j_k)_!\dashv j_k^*$ then shows that $j_k^*D$ is $\sigma'$-local, so $j_k^*D\in\Seg(\Theta_k)$.
Finally, let $D_\alpha$ be a small diagram in $\Seg(\Theta_n)$ and $P=\colim^{\PSh}_\alpha D_\alpha$.
Its colimit in $\Seg(\Theta_n)$ is $\Lseg_{\Theta_n}P$, and the unit $P\to\Lseg_{\Theta_n}P$ lies in $S_{\Theta_n}$ (\cite[{Theorem~9.5.7.1, \href{https://kerodon.net/tag/06VH}{Tag\nobreakspace 06VH}}]{Lur18}, \cite[{Proposition~9.6.9.23, \href{https://kerodon.net/tag/06XQ}{Tag\nobreakspace 06XQ}}]{Lur18}, \cite[{Corollary~9.6.9.25, \href{https://kerodon.net/tag/06XS}{Tag\nobreakspace 06XS}}]{Lur18}), hence in $W$.
As $j_k^*\Lseg_{\Theta_n}P$ is Segal,
\[
  j_k^*\Lseg_{\Theta_n}P\simeq\Lseg_{\Theta_k}j_k^*\Lseg_{\Theta_n}P\simeq\Lseg_{\Theta_k}j_k^*P\simeq\Lseg_{\Theta_k}\colim^{\PSh}_\alpha j_k^*D_\alpha,
\]
which is the colimit of the $j_k^*D_\alpha$ in $\Seg(\Theta_k)$.
\end{proof}

\begin{lemma}[Connectivity is computed on hom-categories]
\label{lem:unival-connective-recursive}
Let $n\geq1$ and $1\leq i\leq n$.
A functor $u\colon C\to D$ in $\Catn{n}$ is $i$-connective (\lk{definition.2.4.2}{Definition\nobreakspace 2.4.2\null }) if and only if $u$ is $0$-connective and for all $x,y\in C$, the induced functor
\[
  \Hom_C(x,y)\longrightarrow\Hom_D\bigl(u(x),u(y)\bigr)
\]
is $(i-1)$-connective in $\Catn{n-1}$.
In particular, for every $n\geq0$ and every $0\leq i\leq n$, $i$-connectivity in $\Catn{n}$ coincides with $(i-1)$-surjectivity in the sense of \cite[{Definition~5.3.1}]{LMGR+24}.
\end{lemma}
\begin{proof}[prf:unival-connective-recursive]
Let $u\colon C\to D$ be a functor in $\Catn{n}$.
For $k=0$, $\Lift_0(u)\colon\Map(c_0,C)\to\Map(c_0,D)$ is $\pi_0$-surjective if and only if $u$ is surjective on objects, which is $(-1)$-surjectivity in \cite[{Definition~5.3.1}]{LMGR+24}.
For $n\geq1$ and $1\leq k\leq n$, fixing the exterior endpoints $(x,y)\in C_0\times C_0$ in $\Lift_k(u)$ applies $\Sigma\dashv\Hom_{(-)}(-,+)$ (\lk{section*.337}{Lemma\nobreakspace 4.1.2\null \nobreakspace\textup{{\textup  {(ii)}}\null }}, \lk{lemma.4.1.5}{Lemma\nobreakspace 4.1.5\null }) to identify the fibre of $\Lift_k(u)$ over $(x,y)$ with
\[
  \Lift_{k-1}\Bigl(\Hom_C(x,y)\longrightarrow\Hom_D\bigl(u(x),u(y)\bigr)\Bigr).
\]
Hence $\Lift_k(u)$ is $\pi_0$-surjective for all $0\leq k\leq i$ if and only if $u$ is $0$-connective and $\Hom_C(x,y)\to\Hom_D(u(x),u(y))$ is $(i-1)$-connective for all $x,y\in C$.
By induction on $i$, this matches the recursive definition of $(i-1)$-surjectivity in \cite[{Definition~5.3.1}]{LMGR+24}.
\end{proof}

\begin{corollary}[Connective functors form a left class]
\label{cor:unival-connective-factorization}
Let $n\geq0$ and $0\leq i\leq n$.
\begin{enumerate}[label=\textup{(\roman*)}]
  \item\ilb{item:unival-connective-factorization-ofs}
    The $i$-connective functors (\lk{definition.2.4.2}{Definition\nobreakspace 2.4.2\null }) form the left class of a factorization system on $\Catn{n}$ whose right class consists of the $(i-1)$-faithful functors in the sense of \cite[{Definition~5.3.1}]{LMGR+24}.
  \item\ilb{item:unival-connective-factorization-closure}
    The $i$-connective functors are closed under composition, pushouts, retracts, small colimits in $\Fun([1],\Catn{n})$, and left cancellation: if $f$ and $g\circ f$ are $i$-connective, so is $g$.
\end{enumerate}
\end{corollary}
\begin{proof}[prf:unival-connective-factorization]
By \lk{lemma.5.3.20}{Lemma\nobreakspace 5.3.20\null }, $i$-connective functors are the $(i-1)$-surjective ones, so~\lk{section*.504}{\textup{{\textup  {(i)}}\null }} is \lk{proposition.A.2.4}{Proposition\nobreakspace A.2.4\null } with $m=i-1$.
The left class is the left orthogonal of the right class (\lk{proposition.1.2.4}{Proposition\nobreakspace 1.2.4\null }), which has the properties of~\lk{section*.505}{\textup{{\textup  {(ii)}}\null }} since $\Catn{n}$ is presentable (\lk{convention.1.1.7}{Convention\nobreakspace 1.1.7\null }, \lk{proposition.1.2.2}{Proposition\nobreakspace 1.2.2\null }).
\end{proof}

\begin{definition}[First-coordinate nerve and reduced Segal simplicial categories]
\label{def:unival-first-coordinate-nerve}
Let $k\geq0$.
Write $\Seg^{\mathrm{red}}(\Delta,\Catn{k})\hookrightarrow\Fun(\Delta^{\op},\Catn{k})$ for the full subcategory spanned by the Segal simplicial objects $E_\bullet$ with $E_0\in\Spa\hookrightarrow\Catn{k}$ (\lk{section*.54}{Proposition\nobreakspace 1.1.24\null \nobreakspace\textup{{\textup  {(i)}}\null }}).
Under the reduced complete Segal nerve $N_{k+1}\colon\Catn{k+1}\hookrightarrow\Fun(\Delta^{\op},\Fun((\Delta^{\op})^k,\Spa))$ (\lk{convention.1.1.16}{Convention\nobreakspace 1.1.16\null }), each slice $(N_{k+1}C)_{m,\bullet}$ ($[m]\in\Delta^{\op}$) is a reduced complete $k$-fold Segal space, hence lies in the essential image of $N_k\colon\Catn{k}\hookrightarrow\Fun((\Delta^{\op})^k,\Spa)$ (\lk{definition.1.1.13}{Definition\nobreakspace 1.1.13\null }, \lk{theorem.A.3.6}{Theorem\nobreakspace A.3.6\null }).
Define the \emph{first-coordinate nerve}
\[
  R_k\colon\Catn{k+1}\hookrightarrow\Seg^{\mathrm{red}}\bigl(\Delta,\Catn{k}\bigr)
\]
by $N_k(R_k(C)_m)\simeq(N_{k+1}C)_{m,\bullet}$ for every $[m]\in\Delta^{\op}$, so that $R_k(C)_0\simeq C_{\leq0}\in\Spa$.
Via composition with $N_k$, $\Seg^{\mathrm{red}}(\Delta,\Catn{k})$ embeds fully faithfully into $\Seg^{\mathrm{red}}(\Delta^{\times(k+1)})\simeq\Seg(\Theta_{k+1})$ (\lk{section*.480}{Lemma\nobreakspace 5.3.4\null \nobreakspace\textup{{\textup  {(ii)}}\null }}, \lk{proposition.5.3.7}{Proposition\nobreakspace 5.3.7\null }), carrying $R_k$ to $N_{\Theta_{k+1}}$ (\lk{proposition.A.3.17}{Proposition\nobreakspace A.3.17\null }); we write $\Luniv_{k+1}\colon\Seg^{\mathrm{red}}(\Delta,\Catn{k})\to\Catn{k+1}$ for the restricted left adjoint (\lk{notation.5.3.6}{Notation\nobreakspace 5.3.6\null }), with unit $E_\bullet\to R_k(\Luniv_{k+1}E_\bullet)$.
\end{definition}

\begin{proposition}[Completion of Segal spaces]
\label{prop:unival-rezk-row-completion}
Let $U\to\widehat U$ denote the reflection of a Segal space $U\in\Seg(\Delta)$ into complete Segal spaces (\lk{theorem.A.3.6}{Theorem\nobreakspace A.3.6\null }).
\begin{enumerate}[label=\textup{(\roman*)}]
  \item\ilb{item:unival-rezk-row-completion-criterion}
  For every map $f\colon U\to V$ in $\Seg(\Delta)$, the map $\widehat U\to\widehat V$ is an equivalence if and only if every object of $V$ is isomorphic in the homotopy category of $V$ to $f(x)$ for some $x\in U_0$, and $f$ induces an equivalence
  \[
    \fib_{(x,y)}\bigl((d_1,d_0)\colon U_1\longrightarrow U_0\times U_0\bigr)
    \xrightarrow{\ \simeq\ }
    \fib_{(f(x),f(y))}\bigl((d_1,d_0)\colon V_1\longrightarrow V_0\times V_0\bigr)
  \]
  for all $x,y\in U_0$.
  \item\ilb{item:unival-rezk-row-completion-unit}
  The map $U_0\to\widehat U_0$ is surjective on $\pi_0$, and $U\to\widehat U$ induces an equivalence on the fibres of $(d_1,d_0)$ over every pair of points of $U_0$.
\end{enumerate}
\end{proposition}
\begin{proof}[prf:unival-rezk-row-completion]
The complete Segal spaces of \lk{definition.1.1.13}{Definition\nobreakspace 1.1.13\null } are those of Rezk (\lk{proposition.A.3.12}{Proposition\nobreakspace A.3.12\null }, \cite[{Proposition~6.4(2)}]{Rez00}).
By \lk{proposition.A.3.13}{Proposition\nobreakspace A.3.13\null }, the map $\widehat U\to\widehat V$ is therefore an equivalence if and only if $f$ is a Dwyer--Kan equivalence: it induces an equivalence of homotopy categories and an equivalence on each fibre in \lk{section*.507}{\textup{{\textup  {(i)}}\null }}.
Applying $\pi_0$ to the fibres gives full faithfulness on homotopy categories, so the two conditions in \lk{section*.507}{\textup{{\textup  {(i)}}\null }} characterize Dwyer--Kan equivalences.

Completion inverts $U\to\widehat U$.
By \lk{section*.507}{\textup{{\textup  {(i)}}\null }}, this unit induces equivalences on the fibres of $(d_1,d_0)$, and every object of $\widehat U$ is isomorphic to the image of a point of $U_0$.
Isomorphic objects of the complete Segal space $\widehat U$ lie in the same component of $\widehat U_0$ \cite[{Corollary~6.5}]{Rez00}, so $U_0\to\widehat U_0$ is surjective on $\pi_0$.
\end{proof}

\begin{lemma}[Completion in the first direction]
\label{lem:unival-first-direction-completion}
Let $k\geq0$, let $E\in\Seg^{\mathrm{red}}(\Delta,\Catn{k})$, put $D:=\Luniv_{k+1}(E)$, and let $q\colon E\to R_k(D)$ be the unit (\lk{definition.5.3.22}{Definition\nobreakspace 5.3.22\null }).
\begin{enumerate}[label=\textup{(\roman*)}]
  \item\ilb{item:unival-first-direction-completion-objects}
  The map $q_0\colon E_0\to D_{\leq0}$ is surjective on $\pi_0$.
  \item\ilb{item:unival-first-direction-completion-homs}
  For all $x,y\in E_0$, the functor $q_1$ induces an equivalence in $\Catn{k}$:
  \[
    \fib_{(x,y)}\bigl(E_1\longrightarrow E_0\times E_0\bigr)
    \xrightarrow{\ \simeq\ }
    \Hom_D(q_0x,q_0y).
  \]
\end{enumerate}
\end{lemma}
\begin{proof}[prf:unival-first-direction-completion]
Let $I:=(\Delta^{\op})^k$, with initial object $o:=([0],\ldots,[0])$, and write $\const(P)$ for the constant diagram $I\to\Spa$ at $P\in\Spa$.
Put $K:=E_0$ and $X_{r,a}:=(N_kE_r)_a$ for $[r]\in\Delta^{\op}$ and $a\in I$.
Then $X_{0,-}\simeq\const(K)$ (\lk{section*.54}{Proposition\nobreakspace 1.1.24\null \nobreakspace\textup{{\textup  {(i)}}\null }}), and every row $X_{\bullet,a}$ is a Segal space because $N_k$ preserves limits (\lk{theorem.A.3.6}{Theorem\nobreakspace A.3.6\null }).

\emph{Step~1: a diagram $B$ with constant objects.}
Let $X_{\bullet,a}\to\widehat X_{\bullet,a}$ be the completion unit of the row at $a$, natural in $a\in I$, and put $S:=\widehat X_{0,o}$.
Restrict the vertices of $\widehat X_{\bullet,a}$ along the map $S\to\widehat X_{0,a}$ induced by $o\to a$:
\[
  B_{r,a}:=\widehat X_{r,a}\mathop{\times}_{(\widehat X_{0,a})^{r+1}}S^{r+1}
  \qquad\bigl([r]\in\Delta^{\op},\ a\in I\bigr).
\]
Then $B_{0,-}=\const(S)$, every row $B_{\bullet,a}$ is a Segal space, and the completion units induce a map $X\to B$, given on objects by a map $K\to S$.
The map $K\to S$ is surjective on $\pi_0$ (\lk{section*.508}{Proposition\nobreakspace 5.3.23\null \nobreakspace\textup{{\textup  {(ii)}}\null }}).

\emph{Step~2: $X$ is the base change of $B$ along $K\to S$, and completion inverts $X_{\bullet,a}\to B_{\bullet,a}$ for every $a\in I$.}
By \lk{section*.508}{Proposition\nobreakspace 5.3.23\null \nobreakspace\textup{{\textup  {(ii)}}\null }} and the definition of $B$, the map $X_{1,a}\to B_{1,a}$ induces equivalences from the fibres over points of $K\times K$ to the fibres over their images in $S\times S$.
With the Segal condition, this gives
\[
  X_{r,-}\xrightarrow{\ \simeq\ }B_{r,-}\mathop{\times}_{\const(S^{r+1})}\const(K^{r+1})
  \qquad(r\geq0).
\]
A path in $S$ transports the identity of its source to an isomorphism between its endpoints in the homotopy category of $B_{\bullet,a}$.
Since $K\to S$ is surjective on $\pi_0$, \lk{section*.507}{Proposition\nobreakspace 5.3.23\null \nobreakspace\textup{{\textup  {(i)}}\null }} applies to $X_{\bullet,a}\to B_{\bullet,a}$.

\emph{Step~3: $B$ is a reduced complete $(k+1)$-fold Segal space.}
In the first direction, $B_{0,-}$ is constant, the rows $B_{\bullet,a}$ are Segal, and $B_{\bullet,o}=\widehat X_{\bullet,o}$ is complete.
It remains to show that $B_{r,-}$ lies in the essential image of $N_k$ for every $r\geq0$.
Every point of $S^{r+1}$ lies in the component of the image of a point of $K^{r+1}$.
By Step~2, every fibre of $B_{r,-}\to\const(S^{r+1})$ is therefore a fibre of $N_k(E_r)\to N_k(K^{r+1})$, so it lies in the essential image of $N_k$.
Each condition of \lk{definition.1.1.13}{Definition\nobreakspace 1.1.13\null } requires a map between limits of values to be an equivalence (\lk{proposition.A.3.12}{Proposition\nobreakspace A.3.12\null }).
For $\const(S^{r+1})\simeq N_k(S^{r+1})$, both limits are $S^{r+1}$.
Hence the corresponding map for $B_{r,-}$ is a map over $S^{r+1}$ that is an equivalence on every fibre.

\emph{Step~4: $X\to B$ is the nerve of $q$.}
Let $Z$ be a reduced complete $(k+1)$-fold Segal space, and let $Z\to B(Z)\to\widehat Z$ be the diagrams of Step~1 formed from $Z$ instead of $X$.
Since $Z_{\bullet,o}$ is complete, $Z_{0,o}\to\widehat Z_{0,o}$ is an equivalence, and Step~2 gives $Z\xrightarrow{\simeq}B(Z)$.
Let $T$ be a $(k+1)$-fold simplicial space with $T_{0,-}$ constant.
Since $[r]\mapsto A^{r+1}$ is the right Kan extension of $A$ along $\{[0]\}\hookrightarrow\Delta^{\op}$,
\[
  \Map(T,B(Z))\simeq
  \Map(T,\widehat Z)\mathop{\times}_{\Map(T_{0,-},\widehat Z_{0,-})}\Map\bigl(T_{0,-},\const(\widehat Z_{0,o})\bigr).
\]
Maps from a constant diagram to $\widehat Z_{0,-}$ factor uniquely through its limit $\widehat Z_{0,o}$, so $\Map(T,Z)\xrightarrow{\simeq}\Map(T,\widehat Z)$.
Taking $T=B$ and $T=X$ gives
\[
  \Map(B,Z)\simeq\Map(B,\widehat Z)\xrightarrow{\ \simeq\ }\Map(X,\widehat Z)\simeq\Map(X,Z),
\]
where the middle map is an equivalence because the rows of $\widehat Z$ are complete and completion inverts $X\to B$ in every row.
By Step~3, $X\to B$ is the reflection of $X$ into reduced complete $(k+1)$-fold Segal spaces.
Under $N_{k+1}$, it is the nerve of $q$ (\lk{theorem.A.3.6}{Theorem\nobreakspace A.3.6\null }, \lk{definition.5.3.22}{Definition\nobreakspace 5.3.22\null }).

\emph{Step~5: $q_0$ is surjective on $\pi_0$, and $q_1$ induces equivalences on hom objects.}
The map $q_0$ is $K\to S$, which is surjective on $\pi_0$ by Step~1.
Since $\Hom_D(q_0x,q_0y)$ is the fibre of $R_k(D)_1\to D_{\leq0}\times D_{\leq0}$ over $(q_0x,q_0y)$ (\lk{section*.337}{Lemma\nobreakspace 4.1.2\null \nobreakspace\textup{{\textup  {(ii)}}\null }}), Step~2 for $r=1$ proves \lk{section*.511}{\textup{{\textup  {(ii)}}\null }}.
\end{proof}

\begin{lemma}[Connective functors are pullback-stable and detected on truncations]
\label{lem:unival-flag-core-connectivity}
For every $0\leq i\leq n$:
\begin{enumerate}[label=\textup{(\roman*)}]
  \item\ilb{item:unival-flag-core-connectivity-pullback-stability-connective-functors} $i$-connective functors in $\Catn{n}$ are stable under pullback;
  \item\ilb{item:unival-flag-core-connectivity-appropriate-truncation} for $C\in\Catn{i}$, a functor $C\to D$ in $\Catn{n}$ is $i$-connective if and only if its factorization $C\to D_{\leq i}$ is $i$-connective.
\end{enumerate}
\end{lemma}
\begin{proof}[prf:unival-flag-core-connectivity]
For a pullback $u'\colon X\times_Y Y'\to Y'$ of $u\colon X\to Y$ and each $0\leq k\leq i$, preservation of pullbacks by $\Map(c_k,-)$ and $\Map(\partial c_k,-)$ identifies $\Lift_k(u')$ as a pullback of $\Lift_k(u)$ in $\Spa$.
Since $\pi_0$-surjections ($0$-connective morphisms) in $\Spa$ are stable under pullback \cite[{Corollary~7.6.3.11, \href{https://kerodon.net/tag/05E5}{Tag\nobreakspace 05E5}}]{Lur18}, $u'$ is $i$-connective (\lk{definition.2.4.2}{Definition\nobreakspace 2.4.2\null }), proving \lk{section*.513}{\textup{{\textup  {(i)}}\null }}.
For \lk{section*.514}{\textup{{\textup  {(ii)}}\null }}, $c_k,\partial c_k\in\Catn{i}$ ($k\leq i$) and $\iota_i\dashv(-)_{\leq i}$ (\lk{section*.54}{Proposition\nobreakspace 1.1.24\null \nobreakspace\textup{{\textup  {(i)}}\null }}, \lk{section*.71}{Lemma\nobreakspace 1.1.29\null \nobreakspace\textup{{\textup  {(ii)}}\null }}) identify $\Lift_k(C\to D_{\leq i})\simeq\Lift_k(C\to D)$.
\end{proof}

\begin{lemma}[Pullbacks of flags over spaces]
\label{lem:unival-flag-pullbacks}
Let $n\geq0$, and regard a space $P\in\Spa$ as the constant flag $P\to\cdots\to P$ in $\fCatn{n}$ (\lk{definition.2.4.3}{Definition\nobreakspace 2.4.3\null }).
For all maps $A_\bullet\to P\leftarrow B_\bullet$ in $\fCatn{n}$, the pullback $A_\bullet\times_PB_\bullet$ in $\fCatn{n}$ exists and has levels $A_k\times_PB_k$ for $0\leq k\leq n$.
\end{lemma}
\begin{proof}[prf:unival-flag-pullbacks]
It suffices to show that the levelwise pullback lies in the full subcategory $\fCatn{n}\subseteq\Fun([n],\Catn{n})$.
Its levels satisfy $A_k\times_PB_k\in\Catn{k}$ (\lk{section*.70}{Lemma\nobreakspace 1.1.29\null \nobreakspace\textup{{\textup  {(i)}}\null }}).
For $i\leq j$, its transition is the composite
\[
  A_i\mathop{\times}_PB_i\longrightarrow A_j\mathop{\times}_PB_i\longrightarrow A_j\mathop{\times}_PB_j
\]
of base changes of the $i$-connective functors $A_i\to A_j$ and $B_i\to B_j$, so it is $i$-connective (\lk{section*.513}{Lemma\nobreakspace 5.3.25\null \nobreakspace\textup{{\textup  {(i)}}\null }}, \lk{section*.505}{Corollary\nobreakspace 5.3.21\null \nobreakspace\textup{{\textup  {(ii)}}\null }}).
\end{proof}

\begin{lemma}[Hom flags]
\label{lem:unival-hom-flags}
Let $m\geq0$.
\begin{enumerate}[label=\textup{(\roman*)}]
  \item\ilb{item:unival-hom-flags-flag}
  For every $C_\bullet\in\fCatn{m+1}$ and all $x,y\in C_0$, the sequence
  \[
    \Hom_C(x,y)_\bullet:=\bigl(\Hom_{C_1}(x,y)\longrightarrow\cdots\longrightarrow\Hom_{C_{m+1}}(x,y)\bigr)
  \]
  is a flagged $(\infty,m)$-category, with $\Hom_C(x,y)_k=\Hom_{C_{k+1}}(x,y)$ for $0\leq k\leq m$.
  \item\ilb{item:unival-hom-flags-detection}
  A map $f\colon A_\bullet\to B_\bullet$ in $\fCatn{m+1}$ is an equivalence if and only if $f_0\colon A_0\to B_0$ is an equivalence and $\Hom_A(x,y)_\bullet\to\Hom_B(f_0x,f_0y)_\bullet$ is an equivalence for all $x,y\in A_0$.
\end{enumerate}
\end{lemma}
\begin{proof}[prf:unival-hom-flags]
\emph{Assertion~\lk{section*.517}{\textup{{\textup  {(i)}}\null }}.}
The category $\Hom_{C_{k+1}}(x,y)$ lies in $\Catn{k}$ (\lk{section*.337}{Lemma\nobreakspace 4.1.2\null \nobreakspace\textup{{\textup  {(ii)}}\null }}).
For $k\leq l$, the functor $C_{k+1}\to C_{l+1}$ is $(k+1)$-connective, so $\Hom_{C_{k+1}}(x,y)\to\Hom_{C_{l+1}}(x,y)$ is $k$-connective (\lk{lemma.5.3.20}{Lemma\nobreakspace 5.3.20\null }).

\emph{Assertion~\lk{section*.518}{\textup{{\textup  {(ii)}}\null }}.}
Suppose that $f_0$ and all maps of hom flags are equivalences, and let $1\leq i\leq m+1$.
The functors $A_0\to A_i$ and $B_0\to B_i$ are $0$-connective (\lk{definition.2.4.3}{Definition\nobreakspace 2.4.3\null }).
By left cancellation along $A_0\to A_i\to B_i$, the functor $f_i$ is $0$-connective (\lk{section*.505}{Corollary\nobreakspace 5.3.21\null \nobreakspace\textup{{\textup  {(ii)}}\null }}).
Every object of $A_i$ is equivalent to the image of an object of $A_0$, so the equivalences in level $i-1$ of the hom flags show that $f_i$ induces equivalences on all hom categories.
Thus $f_i$ is $(-1)$-faithful in the sense of \cite[{Definition~5.3.1}]{LMGR+24}.
It lies in both classes of the factorization system \lk{section*.504}{Corollary\nobreakspace 5.3.21\null \nobreakspace\textup{{\textup  {(i)}}\null }} at $i=0$, so it is an equivalence.
The converse holds by functoriality.
\end{proof}

\begin{theorem}[The Flagged--Segal Equivalence]
\label{thm:unival-flagged-segal}
Let $n\geq0$, with $\fCatn{n}$ and $\ev_k$ as in \lk{definition.2.4.3}{Definition\nobreakspace 2.4.3\null } and the canonical flag functor $(-)_{\leq\bullet}$ of \lk{lemma.2.4.4}{Lemma\nobreakspace 2.4.4\null }.
For $0\leq k\leq n$, let $j_k\colon\Theta_k\hookrightarrow\Theta_n$ be the inclusion.
\begin{enumerate}[label=\textup{(\roman*)}]
  \item\ilb{item:unival-flagged-segal-joint-equivalence}
    Left Kan extension of $u\mapsto u_{\leq\bullet}$ along $\yo_{\Theta_n}\colon\Theta_n\hookrightarrow\Seg(\Theta_n)$ is an equivalence $\Flag$ with inverse $\check{\mathbf c}$:
    \begin{gather*}
      \Flag\colon\Seg(\Theta_n)\;\rightleftarrows\;\fCatn{n}\colon\check{\mathbf c},
      \\
      \Flag(\yo_{\Theta_n}u)\simeq u_{\leq\bullet},
      \qquad
      \check{\mathbf c}(C_\bullet)(u)\simeq\Map_{\fCatn{n}}(u_{\leq\bullet},C_\bullet).
    \end{gather*}
  \item\ilb{item:unival-flagged-segal-joint-levels}
    For $0\leq k\leq n$, restriction along $j_k$ defines a functor $j_k^*\colon\Seg(\Theta_n)\to\Seg(\Theta_k)$ that preserves small colimits, and there are equivalences
    \[
      \Flag(D)_k\simeq\Luniv_k(j_k^*D),
      \qquad
      j_k^*\bigl(\check{\mathbf c}(C_\bullet)\bigr)\simeq\check{\mathbf c}^{(k)}(C_0\to\cdots\to C_k),
    \]
    natural in $D\in\Seg(\Theta_n)$ and $C_\bullet\in\fCatn{n}$, where $\Luniv_k$ and $\check{\mathbf c}^{(k)}$ denote $\Luniv$ and $\check{\mathbf c}$ in dimension $k$.
    In particular, $\ev_n\circ\Flag\simeq\Luniv$.
  \item\ilb{item:unival-flagged-segal-joint-nerve}
    For every $C\in\Catn{n}$, there is a natural equivalence $\check{\mathbf c}(C_{\leq\bullet})\simeq N_{\Theta_n}(C)$.
  \item\ilb{item:nerve-theta-nerve-free-colimits-joint}
    The composite $N_{\Theta_n}\circ\Free\colon\Cpd_n\to\Seg(\Theta_n)$ preserves small colimits.
\end{enumerate}
\end{theorem}
\begin{proof}[prf:unival-flagged-segal]
We induct on $n$ and assume all four assertions in every dimension less than $n$.

\emph{Step~1: there is an adjunction $\Flag\dashv\check{\mathbf c}$, and Assertion~\lk{section*.522}{\textup{{\textup  {(iii)}}\null }} holds.}
The full subcategory $\fCatn{n}\subseteq\Fun([n],\Catn{n})$ is closed under small colimits, computed levelwise (\lk{section*.54}{Proposition\nobreakspace 1.1.24\null \nobreakspace\textup{{\textup  {(i)}}\null }}, \lk{section*.505}{Corollary\nobreakspace 5.3.21\null \nobreakspace\textup{{\textup  {(ii)}}\null }}).
By \lk{section*.499}{Lemma\nobreakspace 5.3.19\null \nobreakspace\textup{{\textup  {(i)}}\null }}, $u\mapsto u_{\leq\bullet}$ carries the underlying square of every generator of $\mathrm{Segal}_{\Theta_n}$ to a levelwise pushout, hence a pushout in $\fCatn{n}$.
Its colimit-preserving extension $\PSh(\Theta_n)\to\fCatn{n}$ \cite[{Theorem~8.4.0.3, \href{https://kerodon.net/tag/03W9}{Tag\nobreakspace 03W9}}]{Lur18} therefore inverts the strongly saturated class $S_{\Theta_n}$ and factors through a colimit-preserving functor $\Flag\colon\Seg(\Theta_n)\to\fCatn{n}$ with $\Flag(\yo_{\Theta_n}u)\simeq u_{\leq\bullet}$ \cite[{Corollary~9.6.3.12, \href{https://kerodon.net/tag/06XT}{Tag\nobreakspace 06XT}}]{Lur18}.
Put $\check{\mathbf c}(C_\bullet)(u)=\Map_{\fCatn{n}}(u_{\leq\bullet},C_\bullet)$; it carries the generator squares to pullbacks, so it lies in $\Seg(\Theta_n)$ (\lk{definition.5.3.1}{Definition\nobreakspace 5.3.1\null }).
The equivalence $\Map(\Flag D,C_\bullet)\simeq\Map(D,\check{\mathbf c}C_\bullet)$ holds for representable $D$ by Yoneda.
Both sides carry colimits in $D$ to limits, and every object of $\Seg(\Theta_n)$ is a small colimit of representables, so $\Flag\dashv\check{\mathbf c}$.
Write $\eta$ and $\varepsilon$ for the unit and the counit.
For $C\in\Catn{n}$, full faithfulness of $(-)_{\leq\bullet}$ (\lk{section*.163}{Lemma\nobreakspace 2.4.4\null \nobreakspace\textup{{\textup  {(ii)}}\null }}) gives
\[
  \check{\mathbf c}(C_{\leq\bullet})(u)\simeq\Map(u_{\leq\bullet},C_{\leq\bullet})\simeq\Map(u,C)=N_{\Theta_n}(C)(u),
\]
naturally in $u\in\Theta_n$ and $C$.

\emph{Step~2: Assertion~\lk{section*.521}{\textup{{\textup  {(ii)}}\null }} holds, and $\eta$ induces its first equivalence.}
Let $0\leq k\leq n$.
For $k<n$, Assertion~\lk{section*.523}{\textup{{\textup  {(iv)}}\null }} in dimension $k$ gives the hypothesis of \lk{section*.501}{Lemma\nobreakspace 5.3.19\null \nobreakspace\textup{{\textup  {(iii)}}\null }}; for $k=n$ no hypothesis is needed.
Hence $j_k^*\colon\Seg(\Theta_n)\to\Seg(\Theta_k)$ is defined and preserves small colimits.

For $v\in\Theta_k$ we have $v_{\leq i}=v$ for $i\geq k$ (\lk{section*.54}{Proposition\nobreakspace 1.1.24\null \nobreakspace\textup{{\textup  {(i)}}\null }}), so $v_{\leq\bullet}\in\Fun([n],\Catn{n})$ is left Kan extended from $[k]$.
Therefore $\Map_{\fCatn{n}}(v_{\leq\bullet},C_\bullet)\simeq\Map_{\fCatn{k}}(v_{\leq\bullet},(C_0\to\cdots\to C_k))$, which is the second equivalence of \lk{section*.521}{\textup{{\textup  {(ii)}}\null }}.
Evaluation at level $k$ defines a map
\[
  p_{k,C}\colon j_k^*\bigl(\check{\mathbf c}(C_\bullet)\bigr)\longrightarrow N_{\Theta_k}(C_k),
  \qquad
  \bigl(v_{\leq\bullet}\to C_\bullet\bigr)\longmapsto\bigl(v\to C_k\bigr),
\]
natural in $C_\bullet\in\fCatn{n}$.
For $Y\in\Seg(\Theta_n)$, let
\[
  b_{k,Y}\colon\Luniv_k(j_k^*Y)\longrightarrow\Flag(Y)_k
\]
be the transpose of $p_{k,\Flag(Y)}\circ j_k^*\eta_Y$ under $\Luniv_k\dashv N_{\Theta_k}$ (\lk{notation.5.3.6}{Notation\nobreakspace 5.3.6\null }).
For $Y=\yo_{\Theta_n}u$, the map $p_{k,\Flag(Y)}\circ j_k^*\eta_Y$ sends $v\to u$ to the induced functor $v\to u_{\leq k}$, so it is the equivalence of \lk{section*.500}{Lemma\nobreakspace 5.3.19\null \nobreakspace\textup{{\textup  {(ii)}}\null }}, and $b_{k,Y}$ is an equivalence because $N_{\Theta_k}$ is fully faithful (\lk{proposition.A.3.17}{Proposition\nobreakspace A.3.17\null }).
Since $\Luniv_k\circ j_k^*$ and $\ev_k\circ\Flag$ preserve small colimits, $b_{k,Y}$ is an equivalence for every $Y$, which is the first equivalence of \lk{section*.521}{\textup{{\textup  {(ii)}}\null }}.

Let $h\colon Y\to\check{\mathbf c}(C_\bullet)$ be a map with transpose $g\colon\Flag(Y)\to C_\bullet$.
By naturality of $p_k$,
\begin{equation}\label{eq:unival-flagged-segal-transpose}
  p_{k,C}\circ j_k^*h\simeq N_{\Theta_k}(g_k)\circ p_{k,\Flag(Y)}\circ j_k^*\eta_Y,
  \qquad\text{with transpose }g_k\circ b_{k,Y}.
\end{equation}

\emph{Step~3: for $n=m+1$, the functor $\check{\mathbf c}$ carries hom flags to hom objects.}
By \lk{proposition.A.3.19}{Proposition\nobreakspace A.3.19\null }, every $Y\in\Seg(\Theta_{m+1})$ is a Segal simplicial object $[r]\mapsto Y_r:=Y([r];-,\ldots,-)$ in $\Seg(\Theta_m)$, with $Y_0$ constant at the space $Y(c_0)$.
For $x,y\in Y(c_0)$, put
\[
  \Hom^{\mathrm h}_Y(x,y):=\fib_{(x,y)}(Y_1\longrightarrow Y_0\times Y_0)\in\Seg(\Theta_m),
\]
with $Y_1(a)=Y(\Sigma a)$ for $a\in\Theta_m$.
We construct, for every $C_\bullet\in\fCatn{m+1}$ and all $x,y\in C_0$, a natural equivalence
\begin{equation}\label{eq:unival-flagged-segal-homs}
  \Hom^{\mathrm h}_{\check{\mathbf c}(C_\bullet)}(x,y)
  \;\simeq\;
  \check{\mathbf c}^{(m)}\bigl(\Hom_C(x,y)_\bullet\bigr)
\end{equation}
(\lk{section*.517}{Lemma\nobreakspace 5.3.27\null \nobreakspace\textup{{\textup  {(i)}}\null }}) under which $p_{k+1,C}$ induces $p_{k,\Hom_C(x,y)}$ for $0\leq k\leq m$.
For $a\in\Theta_m$, we have $(\Sigma a)_{\leq0}=\partial c_1$ and $(\Sigma a)_{\leq k+1}=\Sigma(a_{\leq k})$ (\lk{section*.336}{Lemma\nobreakspace 4.1.2\null \nobreakspace\textup{{\textup  {(i)}}\null }}, \lk{lemma.4.1.5}{Lemma\nobreakspace 4.1.5\null }).
The left-hand side at $a$ is the space of maps of flags $(\Sigma a)_{\leq\bullet}\to C_\bullet$ that restrict to $(x,y)$ at level $0$.
Since the constant diagram at $\partial c_1$ is left Kan extended from level $0$, these are the maps $\Sigma(a_{\leq\bullet})\to(C_1\to\cdots\to C_{m+1})$ of diagrams under $\partial c_1$.
By the adjunction $\Sigma\dashv\Hom_{(-)}(-,+)$ (\lk{section*.337}{Lemma\nobreakspace 4.1.2\null \nobreakspace\textup{{\textup  {(ii)}}\null }}), they are the maps $a_{\leq\bullet}\to\Hom_C(x,y)_\bullet$ in $\fCatn{m}$, and evaluation at level $k+1$ becomes evaluation at level $k$.

\emph{Step~4: for $n=m+1$, the unit $\eta_Y$ is an equivalence for every $Y\in\Seg(\Theta_{m+1})$.}
Put $C_\bullet:=\Flag(Y)$.
Since $p_{0,C}$ and $b_{0,Y}$ are equivalences, $\eta_Y$ is an equivalence at $c_0$, and we identify $K:=Y(c_0)$ with $C_0$.
Let $x,y\in K$, and put $H:=\Hom^{\mathrm h}_Y(x,y)$ and $M_\bullet:=\Hom_C(x,y)_\bullet$.
By \lk{equation.5.2}{Equation\nobreakspace 5.2\null }, $\eta_Y$ induces a map
\[
  h\colon H\longrightarrow\check{\mathbf c}^{(m)}(M_\bullet),
  \qquad\text{with transpose }\phi\colon\Flag^{(m)}(H)\longrightarrow M_\bullet.
\]
We show that $\phi_k$ is an equivalence for $0\leq k\leq m$.
By \lk{equation.5.1}{Equation\nobreakspace 5.1\null } in dimension $m$, $\phi_k\circ b_{k,H}$ is the transpose of $p_{k,M}\circ j_k^*h$.
By Step~3, $p_{k,M}\circ j_k^*h$ is the map induced on hom objects over $(x,y)$ by
\begin{equation}\label{eq:unival-flagged-segal-unit}
  p_{k+1,C}\circ j_{k+1}^*\eta_Y\colon j_{k+1}^*Y\longrightarrow N_{\Theta_{k+1}}(C_{k+1}).
\end{equation}
Its transpose is the equivalence $b_{k+1,Y}$, so it is the unit of $\Luniv_{k+1}\dashv N_{\Theta_{k+1}}$ at $j_{k+1}^*Y$.
By \lk{proposition.A.3.19}{Proposition\nobreakspace A.3.19\null }, we can compute this unit in rows, where $j_{k+1}^*Y$ has the rows $j_k^*Y_r$.
\begin{enumerate}[label=\textup{(\alph*)}]
  \item Put $W_r:=\Luniv_k(j_k^*Y_r)\simeq\Flag^{(m)}(Y_r)_k$.
  The equivalence $\Flag^{(m)}$ preserves limits.
  The constant presheaf at a space $P$ is $N_{\Theta_m}(P)$ (\lk{section*.54}{Proposition\nobreakspace 1.1.24\null \nobreakspace\textup{{\textup  {(i)}}\null }}, \lk{proposition.A.3.17}{Proposition\nobreakspace A.3.17\null }), so $\Flag^{(m)}$ carries it to the constant flag at $P$ by \lk{section*.522}{\textup{{\textup  {(iii)}}\null }} in dimension $m$.
  Since pullbacks over constant flags are computed levelwise (\lk{lemma.5.3.26}{Lemma\nobreakspace 5.3.26\null }), $W\in\Seg^{\mathrm{red}}(\Delta,\Catn{k})$ with $W_0\simeq K$, and
  \[
    \Luniv_k(j_k^*H)\xrightarrow{\ \simeq\ }\fib_{(x,y)}(W_1\longrightarrow K\times K).
  \]
  \item For $D\in\Catn{k+1}$, the rows of $N_{\Theta_{k+1}}(D)$ are $N_{\Theta_k}(R_k(D)_r)$, since both restrict to $(N_{k+1}D)_{r,\bullet}$ along $\delta_k$ (\lk{proposition.5.3.7}{Proposition\nobreakspace 5.3.7\null }, \lk{proposition.A.3.17}{Proposition\nobreakspace A.3.17\null }, \lk{definition.5.3.22}{Definition\nobreakspace 5.3.22\null }).
  Applying $\Luniv_k\dashv N_{\Theta_k}$ in every degree $r$ gives
  \[
    \Map_{\Seg(\Theta_{k+1})}\bigl(j_{k+1}^*Y,N_{\Theta_{k+1}}(D)\bigr)
    \simeq\Map_{\Seg^{\mathrm{red}}(\Delta,\Catn{k})}\bigl(W,R_k(D)\bigr),
  \]
  naturally in $D$.
  Hence $C_{k+1}\simeq\Luniv_{k+1}(W)$, and the unit \lk{equation.5.3}{Equation\nobreakspace 5.3\null } is in degree $r$ the composite
  \[
    j_k^*Y_r\longrightarrow N_{\Theta_k}(W_r)\xrightarrow{\ N_{\Theta_k}(q_r)\ }N_{\Theta_k}\bigl(R_k(C_{k+1})_r\bigr)
  \]
  of the unit of $\Luniv_k\dashv N_{\Theta_k}$ and the nerve of the unit $q\colon W\to R_k(\Luniv_{k+1}W)$.
\end{enumerate}
On the fibres over $(x,y)$ in degree $1$, the first map transposes to the equivalence in \textup{(a)}, and $q_1$ induces an equivalence $\fib_{(x,y)}(W_1\to K\times K)\simeq\Hom_{C_{k+1}}(x,y)=M_k$ (\lk{section*.511}{Lemma\nobreakspace 5.3.24\null \nobreakspace\textup{{\textup  {(ii)}}\null }}).
The transpose $\phi_k\circ b_{k,H}$ of the composite is the composite of these two equivalences.
Since $b_{k,H}$ is an equivalence, so is $\phi_k$.

By the induction hypothesis, $h\simeq\check{\mathbf c}^{(m)}(\phi)\circ\eta^{(m)}_H$ is an equivalence.
Hence $\eta_Y$ is an equivalence at $c_0$ and at $\Sigma a$ for every $a\in\Theta_m$, and the Segal condition makes it an equivalence.

\emph{Step~5: Assertion~\lk{section*.520}{\textup{{\textup  {(i)}}\null }} holds.}
For $n=0$, the adjunction is the identity of $\Spa$.
Let $n=m+1$.
By Step~4 and the triangle identity $\check{\mathbf c}(\varepsilon_C)\circ\eta_{\check{\mathbf c}(C_\bullet)}\simeq\id$, $\check{\mathbf c}(\varepsilon_C)$ is an equivalence for every $C_\bullet\in\fCatn{m+1}$.
It remains to show that $\check{\mathbf c}$ detects equivalences.
Let $f\colon A_\bullet\to B_\bullet$ be a map such that $\check{\mathbf c}(f)$ is an equivalence.
Its value at $c_0$ is $f_0$.
By \lk{equation.5.2}{Equation\nobreakspace 5.2\null }, $\check{\mathbf c}^{(m)}$ carries $\Hom_A(x,y)_\bullet\to\Hom_B(f_0x,f_0y)_\bullet$ to an equivalence for all $x,y\in A_0$, so this map of hom flags is an equivalence by the induction hypothesis.
Hence $f$ is an equivalence (\lk{section*.518}{Lemma\nobreakspace 5.3.27\null \nobreakspace\textup{{\textup  {(ii)}}\null }}).

\emph{Step~6: Assertion~\lk{section*.523}{\textup{{\textup  {(iv)}}\null }} holds.}
By Step~1, $N_{\Theta_n}\circ\Free\simeq\check{\mathbf c}\circ(-)_{\leq\bullet}\circ\Free$.
The functor $(-)_{\leq\bullet}\circ\Free\colon\Cpd_n\to\fCatn{n}$ preserves small colimits (\lk{section*.166}{Lemma\nobreakspace 2.4.5\null \nobreakspace\textup{{\textup  {(ii)}}\null }}), and $\check{\mathbf c}$ is an equivalence by Step~5.
\end{proof}

\section{The algebraic nerve theorem}\label{sec:nerve-algebraic}

\begin{theorem}[Algebraic nerve theorem]
\label{thm:nerve-algebraic}
Let $n\geq0$, with $\Free\dashv U_n\colon\Cpd_n\rightleftarrows\Catn{n}$ (\lk{proposition.2.7.2}{Proposition\nobreakspace 2.7.2\null }), free-category monad $\Tmon{n}=U_n\Free$ (\lk{notation.2.7.5}{Notation\nobreakspace 2.7.5\null }), and comparison functor $\kappa_n\colon\Catn{n}\to\Alg_{\Tmon{n}}(\Cpd_n)$ (\lk{notation.5.1.17}{Notation\nobreakspace 5.1.17\null }).
\begin{enumerate}[label=\textup{(\roman*)}]
  \item\ilb{item:nerve-algebraic-monadicity}
  The functor $\Phi_{\cO}$ of \lk{proposition.5.1.18}{Proposition\nobreakspace 5.1.18\null } is an equivalence of $\infty$-categories over $\Cpd_n$,
  \[
    \Phi_{\cO}\colon\Seg(\underline{\Mol}_n)\xrightarrow{\ \simeq\ }\Alg_{\Tmon{n}}(\Cpd_n).
  \]
  \item\ilb{item:nerve-algebraic-density-globular-category}
  Restriction along $j_{\Theta}\colon\Theta_n\hookrightarrow\underline{\Mol}_n$ (\lk{notation.5.3.17}{Notation\nobreakspace 5.3.17\null }) and right Kan extension define an adjoint equivalence
  \[
    j_{\Theta}^*\colon\Seg(\underline{\Mol}_n)\;\rightleftarrows\;\Seg(\Theta_n)\colon\Ran_{\Theta_n}.
  \]
  \item\ilb{item:nerve-algebraic-univalence-free-algebras}
  Under $\Alg_{\Tmon{n}}(\Cpd_n)\simeq\Seg(\underline{\Mol}_n)\simeq\Seg(\Theta_n)$, the comparison functor $\kappa_n$ is fully faithful with left adjoint $\Luniv\colon\Alg_{\Tmon{n}}(\Cpd_n)\to\Catn{n}$ (\lk{notation.5.3.6}{Notation\nobreakspace 5.3.6\null }) and corresponds to the reflective full embedding
  \[
    N_{\Theta_n}\colon\Catn{n}\hookrightarrow\Seg(\Theta_n).
  \]
\end{enumerate}
\end{theorem}
\begin{proof}[prf:nerve-algebraic]
\emph{Assertion~\lk{section*.525}{\textup{{\textup  {(i)}}\null }}.}
This is \lk{section*.447}{Proposition\nobreakspace 5.1.18\null \nobreakspace\textup{{\textup  {(ii)}}\null }}.

\emph{Assertion~\lk{section*.526}{\textup{{\textup  {(ii)}}\null }}.}
Right Kan extension $\Ran_{\Theta_n}$ along $j_{\Theta}^{\op}$ is right adjoint to $j_{\Theta}^*$ on presheaves (dual of \cite[{Corollary~7.3.6.3, \href{https://kerodon.net/tag/030B}{Tag\nobreakspace 030B}}]{Lur18}).

\emph{Step~1: $\Ran_{\Theta_n}$ preserves Segal presheaves.}
Let $G\in\Seg(\Theta_n)$ and $P\in\underline{\Mol}_n$.
By the Yoneda lemma, this adjunction, and $j_{\Theta}^*\yo(P)=N_{\Theta_n}(P)$ (\lk{definition.5.1.1}{Definition\nobreakspace 5.1.1\null }, \lk{notation.5.3.5}{Notation\nobreakspace 5.3.5\null }), which lies in $\Seg(\Theta_n)$,
\[
  (\Ran_{\Theta_n}G)(P)\simeq\Map_{\PSh(\Theta_n)}\bigl(N_{\Theta_n}(P),G\bigr)=\Map_{\Seg(\Theta_n)}\bigl(N_{\Theta_n}(P),G\bigr).
\]
By \lk{corollary.3.3.19}{Corollary\nobreakspace 3.3.19\null } and \lk{section*.523}{Theorem\nobreakspace 5.3.28\null \nobreakspace\textup{{\textup  {(iv)}}\null }}, $N_{\Theta_n}(P)\simeq\colim^{\Seg(\Theta_n)}_{(\Atom_n)_{/\Gen(P)}}N_{\Theta_n}(A)$ in $\Seg(\Theta_n)$.
Applying $\Map_{\Seg(\Theta_n)}(-,G)$ gives $(\Ran_{\Theta_n}G)(P)\xrightarrow{\simeq}\lim_{((\Atom_n)_{/\Gen(P)})^{\op}}(\Ran_{\Theta_n}G)(A)$, so $\Ran_{\Theta_n}G\in\Seg(\underline{\Mol}_n)$ (\lk{definition.5.1.5}{Definition\nobreakspace 5.1.5\null }).

\emph{Step~2: the unit is an equivalence.}
By \lk{lemma.5.3.18}{Lemma\nobreakspace 5.3.18\null } and Step~1, the adjunction restricts to $j_{\Theta}^*\dashv\Ran_{\Theta_n}\colon\Seg(\underline{\Mol}_n)\rightleftarrows\Seg(\Theta_n)$, whose counit $j_{\Theta}^*\Ran_{\Theta_n}\xrightarrow{\simeq}\id_{\Seg(\Theta_n)}$ is an equivalence because $j_{\Theta}$ is fully faithful (dual of \cite[{Corollary~7.3.6.15, \href{https://kerodon.net/tag/030S}{Tag\nobreakspace 030S}}]{Lur18}).
Fix $F\in\Seg(\underline{\Mol}_n)$, put $G:=\Ran_{\Theta_n}(j_{\Theta}^*F)\in\Seg(\underline{\Mol}_n)$, and let $\eta\colon F\to G$ be the unit.
By the triangle identity, $j_{\Theta}^*\eta$ is an equivalence, so $\eta_{c_k}$ is an equivalence for every $0\leq k\leq n$.
We prove by induction on $k$ that $\eta_P$ is an equivalence for every $P\in\Mol_k$, viewed in $\underline{\Mol}_n$ via \lk{section*.428}{Lemma\nobreakspace 5.1.2\null \nobreakspace\textup{{\textup  {(i)}}\null }}.
For $k=0$, $\Mol_0\simeq\ast$ (\lk{lemma.3.1.18}{Lemma\nobreakspace 3.1.18\null }), so $P\simeq c_0$ and $\eta_P=\eta_{c_0}$ is an equivalence.
For a $k$-atom $\At(B)$ with $k>0$, by \lk{theorem.5.2.12}{Theorem\nobreakspace 5.2.12\null }, naturally in $F$, $F(\At B)\simeq R_B(F)$; hence $\eta_{\At(B)}$ is the map $R_B(F)\to R_B(G)$ induced by $\eta$.
In the pullback defining $R_B$ (\lk{section*.455}{Lemma\nobreakspace 5.2.4\null \nobreakspace\textup{{\textup  {(i)}}\null }}), the globe terms are equivalences by $j_{\Theta}^*\eta$, and the face terms $\eta_{B_j^\epsilon}$ are equivalences by induction since $j<k$, so $\eta_{\At(B)}$ is an equivalence.
Now let $P\in\Mol_k$.
In the defining Segal limit for $P$ (\lk{definition.5.1.5}{Definition\nobreakspace 5.1.5\null }), each indexing computad map $\Gen(A)\to\Gen(P)$ sends the generator of its atom to a generator of $P$ in the same dimension (\lk{section*.289}{Lemma\nobreakspace 3.3.9\null \nobreakspace\textup{{\textup  {(ii)}}\null }}).
Since $\Gen(P)$ has no generators above $k$ (\lk{lemma.3.1.9}{Lemma\nobreakspace 3.1.9\null }, \lk{corollary.2.6.9}{Corollary\nobreakspace 2.6.9\null }), each such $A$ has dimension at most $k$.
Thus $\eta_P$ is a limit of equivalences, completing the induction.
At $k=n$ this proves that the unit is an equivalence, hence that $j_{\Theta}^*\dashv\Ran_{\Theta_n}$ is an adjoint equivalence.

\emph{Assertion~\lk{section*.527}{\textup{{\textup  {(iii)}}\null }}.}
Under \lk{section*.525}{\textup{{\textup  {(i)}}\null }} (\lk{section*.447}{Proposition\nobreakspace 5.1.18\null \nobreakspace\textup{{\textup  {(ii)}}\null }}), the functor $\kappa_n\colon\Catn{n}\to\Alg_{\Tmon{n}}(\Cpd_n)$ corresponds to the restricted nerve $N_{\underline{\Mol}_n}\colon\Catn{n}\to\Seg(\underline{\Mol}_n)$.
Composing with \lk{section*.526}{\textup{{\textup  {(ii)}}\null }} carries $N_{\underline{\Mol}_n}$ to $j_{\Theta}^*\circ N_{\underline{\Mol}_n}=N_{\Theta_n}\colon\Catn{n}\hookrightarrow\Seg(\Theta_n)$ (\lk{notation.5.3.5}{Notation\nobreakspace 5.3.5\null }, \lk{proposition.A.3.18}{Proposition\nobreakspace A.3.18\null }), which is a reflective full embedding with left adjoint $\Luniv$ (\lk{proposition.A.3.17}{Proposition\nobreakspace A.3.17\null }, \lk{notation.5.3.6}{Notation\nobreakspace 5.3.6\null }).
\end{proof}

\begin{corollary}[Free $\Tmon{n}$-algebras come from $(\infty,n)$-categories]
\label{cor:nerve-free-algebras-in-image}
Let $n\geq0$.
For every $X\in\Cpd_n$, the canonical algebra map
\[
  \Free_{\Tmon{n}}X\xrightarrow{\ \simeq\ }\kappa_n(\Free X)
\]
is an equivalence in $\Alg_{\Tmon{n}}(\Cpd_n)$ (\lk{notation.5.1.17}{Notation\nobreakspace 5.1.17\null }).
\end{corollary}
\begin{proof}[prf:nerve-free-algebras-in-image]
Applying the equivalence $\Phi_{\cO}\colon\Seg(\underline{\Mol}_n)\xrightarrow{\simeq}\Alg_{\Tmon{n}}(\Cpd_n)$ over $\Cpd_n$ (\lk{section*.447}{Proposition\nobreakspace 5.1.18\null \nobreakspace\textup{{\textup  {(ii)}}\null }}) to the natural equivalence $\alpha_X\colon\Free_{\cO}X\xrightarrow{\simeq}N_{\underline{\Mol}_n}(\Free X)$ (\lk{lemma.5.1.16}{Lemma\nobreakspace 5.1.16\null }) yields
\[
  \Free_{\Tmon{n}}X\simeq\Phi_{\cO}(\Free_{\cO}X)\xrightarrow[\;\simeq\;]{\;\Phi_{\cO}(\alpha_X)\;}\Phi_{\cO}\bigl(N_{\underline{\Mol}_n}(\Free X)\bigr)\simeq\kappa_n(\Free X).
\]
\end{proof}

\begin{remark}[Relation to the literature]
\label{rem:nerve-literature}
\lk{section*.525}{Theorem\nobreakspace 5.4.1\null \nobreakspace\textup{{\textup  {(i)}}\null }} applies Chu--Haugseng's theory of algebraic patterns and polynomial monads \cite{CH21}, extending the $1$-categorical monads-with-arities framework of Berger--Melli\`es--Weber \cite{BMW12}, to the free $(\infty,n)$-category monad $\Tmon{n}$.
\lk{section*.526}{Theorem\nobreakspace 5.4.1\null \nobreakspace\textup{{\textup  {(ii)}}\null }} shows that $\Theta_n$ is dense inside $\underline{\Mol}_n$ for Segal presheaves.
In the terminology of Ayala--Francis \cite[{Theorem~0.26}]{AF18} (cf.\ Loubaton \cite[{Theorem~3.5.5}]{Lou25}), objects of $\Seg(\Theta_n)$ are \emph{flagged $(\infty,n)$-categories}.
The proof of the Flagged--Segal Equivalence $\Seg(\Theta_n)\simeq\fCatn{n}$ (\lk{theorem.5.3.28}{Theorem\nobreakspace 5.3.28\null }) uses Rezk's criterion for completion (\lk{proposition.5.3.23}{Proposition\nobreakspace 5.3.23\null }), the connective--faithful factorization system (\lk{corollary.5.3.21}{Corollary\nobreakspace 5.3.21\null }), and Haugseng's comparison of Segal presheaves on $\Theta_n$ with iterated simplicial objects (\lk{proposition.A.3.19}{Proposition\nobreakspace A.3.19\null }).
\end{remark}

\endgroup 
\begingroup 
\nn{}

\chapter{Pasting computads}\label{chap:pcpd-pasting-computads}

A computad $X\in\Cpd_n$ is a pasting $n$-computad when its free $(\infty,n)$-category $\Free X\in\Catn{n}$ is gaunt (\lk{definition.6.1.1}{Definition\nobreakspace 6.1.1\null }).
The Pasting Theorem characterizes pasting computads by contractibility of their molecular labelling stabilizers $\operatorname{Stab}_{\Aut_{\Mol_k}(P)}(f)$ and establishes an equivalence $(-)^{\mathrm{str}}\colon\Cpd_n^{\mathrm{paste}}\xrightarrow{\simeq}\Pol_n^{\mathrm{htpy}}$ with Chanavat's homotopy $n$-polygraphs (\lk{theorem.6.1.12}{Theorem\nobreakspace 6.1.12\null }).
In particular, subcomputads of pasting computads remain pasting (\lk{corollary.6.1.21}{Corollary\nobreakspace 6.1.21\null }).
For every $X\in\Cpd_n^{\mathrm{paste}}$ and every $2\leq m\leq n$, the free category $\Free X$ contains no non-identity scalar $m$-cells (\lk{proposition.6.1.23}{Proposition\nobreakspace 6.1.23\null }).
For a finite discrete $d$-computad $K$ whose $(d-1)$-skeleton is pasting, the space of $d$-cells of $\Free K$ with fixed boundary and fixed generator degrees decomposes over a finite poset (\lk{theorem.6.2.11}{Theorem\nobreakspace 6.2.11\null }).
This space has finite CW homotopy type, as do its homotopy orbits under suitable actions of cyclic groups of prime order (\lk{theorem.6.2.12}{Theorem\nobreakspace 6.2.12\null }).
Since $BC_r$ does not have finite CW homotopy type, we deduce that every pasting-labellable molecule $P\in\Mol_n$ is rigid, that is, $\Aut_{\Mol_n}(P)\simeq\ast$ (\lk{theorem.6.3.5}{Theorem\nobreakspace 6.3.5\null }).
A discrete computad is pasting if and only if every molecule that it admits is rigid (\lk{corollary.6.3.8}{Corollary\nobreakspace 6.3.8\null }).
A finite discrete $d$-computad with pasting $(d-1)$-skeleton is pasting if and only if the stabilizer of every labelling of a $d$-molecule is equivalent to a finite discrete group (\lk{corollary.6.3.10}{Corollary\nobreakspace 6.3.10\null }).
For an augmented directed complex $\Lambda$ with a finite loop-free unital basis in degrees at most $n$, every molecule labelled in the computad $X_\Lambda$ of atoms is rigid, and the Steiner nerve $\nu\Lambda$ is the free $(\infty,n)$-category on $X_\Lambda$ (\lk{theorem.6.4.5}{Theorem\nobreakspace 6.4.5\null }).
For every $n\geq4$, a finite discrete $n$-computad that is not $0$-truncated is constructed in \lk{chapter.21}{Chapter\nobreakspace 21\null } (\lk{example.21.1.18}{Example\nobreakspace 21.1.18\null }).

Pasting-labellable molecules of dimension one or two are anchored (\lk{proposition.6.5.5}{Proposition\nobreakspace 6.5.5\null }).
The case of higher dimensions is open (\lk{question.6.5.8}{Question\nobreakspace 6.5.8\null }).

This chapter relies on \lk{section.A.3}{Section\nobreakspace A.3\null } and \lk{section.A.8}{Section\nobreakspace A.8\null } of the literature appendix.

\section[Pasting computads and the Pasting Theorem]{Pasting computads, homotopy polygraphs, and the Pasting Theorem}\label{sec:pcpd-strictness}

\begin{definition}[Pasting computads]
\label{def:pcpd-pasting-computads}
Let $n\geq0$.
A computad $X\in\Cpd_n$ is a \emph{pasting $n$-computad} if its free $(\infty,n)$-category $\Free X\in\Catn{n}$ (\lk{definition.2.1.2}{Definition\nobreakspace 2.1.2\null }) is gaunt.
Write $\Cpd_n^{\mathrm{paste}}\hookrightarrow\Cpd_n$ for the full subcategory of pasting $n$-computads.
\end{definition}

\begin{definition}[Strict polygraphs]
\label{def:pcpd-strict-polygraphs}
Let $n\geq0$.
The ordinary category $\Pol_n$ of \emph{strict $n$-polygraphs} and the free strict $n$-category functor $\Free_{\Pol_n}\colon\Pol_n\to\StrCat_n$ are defined recursively.
For $n=0$, set $\Pol_0:=\Set$ and $\Free_{\Pol_0}:=\id$.
For $n\geq1$, an object $K=(K_{\leq n-1},E_n(K),\partial_n^K)\in\Pol_n$ consists of:
\begin{enumerate}[label=\textup{(\arabic*)}]
  \item a strict $(n-1)$-polygraph $K_{\leq n-1}\in\Pol_{n-1}$;
  \item a set $E_n(K)$ of $n$-generators;
  \item an attaching function
  \[
    \partial_n^K\colon E_n(K)\longrightarrow\Hom_{\StrCat_{n-1}}\bigl(\partial c_n,\Free_{\Pol_{n-1}}(K_{\leq n-1})\bigr).
  \]
\end{enumerate}
The free strict $n$-category $\Free_{\Pol_n}(K)$ is the pushout in $\StrCat_n$,
\[
  \Free_{\Pol_n}(K)=\Free_{\Pol_{n-1}}(K_{\leq n-1})\mathop{\amalg}_{E_n(K)\times\partial c_n}\bigl(E_n(K)\times c_n\bigr).
\]
A morphism $f=(f_{\leq n-1},f_n)\colon K\to L$ in $\Pol_n$ consists of a morphism $f_{\leq n-1}\colon K_{\leq n-1}\to L_{\leq n-1}$ in $\Pol_{n-1}$ and a function $f_n\colon E_n(K)\to E_n(L)$ satisfying
\[
  \Free_{\Pol_{n-1}}(f_{\leq n-1})_*\circ\partial_n^K=\partial_n^L\circ f_n
\]
as functions $E_n(K)\to\Hom_{\StrCat_{n-1}}(\partial c_n,\Free_{\Pol_{n-1}}(L_{\leq n-1}))$.
For every $0\leq k\leq n$, write $K_{\leq k}\in\Pol_k$ for the iterated $k$-skeleton of $K$.
Put $E_0(K):=K_{\leq0}$ and $E_k(K):=E_k(K_{\leq k})$ for $0<k<n$.
\end{definition}

\begin{lemma}[Free strict polygraphs are gaunt]
\label{lem:pcpd-free-polygraph-gaunt}
Let $n\geq0$ and let $K\in\Pol_n$ (\lk{definition.6.1.2}{Definition\nobreakspace 6.1.2\null }).
For each $k\geq1$, write $\Bdeloop{k}\N\in\StrCat_k$ for the strict $k$-category with a unique $j$-cell for every $0\leq j<k$, $k$-cells $\N$, and every composition $\circ_i$ ($0\leq i<k$) given by addition.
\begin{enumerate}[label=\textup{(\roman*)}]
  \item\ilb{item:pcpd-free-polygraph-gaunt-lower-truncations-strict-polygraphs}
    If $n\geq1$, the underlying strict $(n-1)$-category of $\Free_{\Pol_n}(K)$ is $\Free_{\Pol_{n-1}}(K_{\leq n-1})$.
  \item\ilb{item:pcpd-free-polygraph-gaunt-generation-strict-cells-generators-identities}
    For every $1\leq k\leq n$, every $k$-cell of $\Free_{\Pol_n}(K)$ is generated from $E_k(K)$ and identities of $(k-1)$-cells under the strict compositions $\circ_0,\ldots,\circ_{k-1}$.
  \item\ilb{item:pcpd-free-polygraph-gaunt-weighted-degree-functors-polygraphs}
    For every $1\leq k\leq n$ and every weight $w\colon E_k(K)\to\N$, there is a unique strict functor
    \[
      \deg_w^{\mathrm{str}}\colon\Free_{\Pol_k}(K_{\leq k})\longrightarrow\Bdeloop{k}\N
    \]
    sending each $e\in E_k(K)$ to $w(e)$.
    Write $\deg_k^{\mathrm{str}}$ for the case of constant weight~$1$.
    A $k$-cell $u$ of $\Free_{\Pol_k}(K_{\leq k})$ satisfies $\deg_k^{\mathrm{str}}(u)=0$ if and only if $u$ is an identity.
  \item\ilb{item:pcpd-free-polygraph-gaunt-strict-polygraphs}
    The strict $n$-category $\Free_{\Pol_n}(K)$ is gaunt.
\end{enumerate}
\end{lemma}
\begin{proof}[prf:pcpd-free-polygraph-gaunt]
\emph{Assertion~\lk{section*.530}{\textup{{\textup  {(i)}}\null }}.}
Discarding $n$-cells $\StrCat_n\to\StrCat_{n-1}$ is left adjoint to the functor adjoining a unique $n$-cell between every parallel pair of $(n-1)$-cells.
Hence it preserves the strict pushout defining $\Free_{\Pol_n}(K)$ and carries $\partial c_n\to c_n$ to an isomorphism, giving $(\Free_{\Pol_n}(K))_{\leq n-1}\cong\Free_{\Pol_{n-1}}(K_{\leq n-1})$.
In particular, for every $0\leq k\leq n$, the $k$-cells of $\Free_{\Pol_n}(K)$ coincide with those of $\Free_{\Pol_k}(K_{\leq k})$.

\emph{Assertion~\lk{section*.531}{\textup{{\textup  {(ii)}}\null }}.}
The subset $S$ of $k$-cells of $\Free_{\Pol_k}(K_{\leq k})$ generated from $E_k(K)$ and identities under $\circ_0,\ldots,\circ_{k-1}$ forms, together with $\Free_{\Pol_{k-1}}(K_{\leq k-1})$, a strict $k$-category $C'$ equipped with an injective-on-cells functor $i\colon C'\to\Free_{\Pol_k}(K_{\leq k})$ through which the defining pushout cocone factors.
The induced functor $\rho\colon\Free_{\Pol_k}(K_{\leq k})\to C'$ satisfies $i\circ\rho=\id$ by pushout uniqueness, so $i$ is surjective on $k$-cells.

\emph{Assertion~\lk{section*.532}{\textup{{\textup  {(iii)}}\null }}.}
The unique functor $\Free_{\Pol_{k-1}}(K_{\leq k-1})\to\Bdeloop{k}\N$ and the map $e\mapsto w(e)$ on $E_k(K)\times c_k$ agree on $E_k(K)\times\partial c_k$, so they induce a unique strict functor $\deg_w^{\mathrm{str}}\colon\Free_{\Pol_k}(K_{\leq k})\to\Bdeloop{k}\N$.
The subset of $k$-cells consisting of identities together with $k$-cells $u$ having $\deg_k^{\mathrm{str}}(u)>0$ contains $E_k(K)$ and all identities, and is closed under $\circ_0,\ldots,\circ_{k-1}$ by additivity of $\deg_k^{\mathrm{str}}$.
By \lk{section*.531}{\textup{{\textup  {(ii)}}\null }}, this subset equals all $k$-cells.
Since $\deg_k^{\mathrm{str}}$ vanishes on identities, $\deg_k^{\mathrm{str}}(u)=0$ if and only if $u$ is an identity.

\emph{Assertion~\lk{section*.533}{\textup{{\textup  {(iv)}}\null }}.}
Let $1\leq k\leq n$, and let $u$ be a $k$-cell of $\Free_{\Pol_n}(K)$ with inverse $v$.
Then $0=\deg_k^{\mathrm{str}}(v\circ_{k-1}u)=\deg_k^{\mathrm{str}}(v)+\deg_k^{\mathrm{str}}(u)$, which forces $\deg_k^{\mathrm{str}}(u)=0$.
By \lk{section*.532}{\textup{{\textup  {(iii)}}\null }}, $u$ is an identity, so $\Free_{\Pol_n}(K)\in\Gaunt_n$.
\end{proof}

\begin{lemma}[Globe test for $0$-truncation]
\label{lem:pcpd-globe-test}
Let $n\geq0$ and let $C\in\Catn{n}$.
Then $C$ is $0$-truncated if and only if $\Map(c_n,C)$ is discrete, and if and only if for every $0\leq k\leq n$, $\Map(c_k,C)$ is discrete.
\end{lemma}
\begin{proof}[prf:pcpd-globe-test]
If $C$ is $0$-truncated, then for every $0\leq k\leq n$, the space $\Map(c_k,C)$ is discrete by definition \cite[{Definition~4.7.1.1, \href{https://kerodon.net/tag/05EC}{Tag\nobreakspace 05EC}}]{Lur18}, and in particular $\Map(c_n,C)$ is discrete.
Conversely, assume that $\Map(c_n,C)$ is discrete, and let $0\leq k<n$.
Iterating \lk{section*.64}{Proposition\nobreakspace 1.1.28\null \nobreakspace\textup{{\textup  {(iii)}}\null }\nobreakspace\textup{{\textup  {(b)}}\null }} gives $\walkingid^{n-k}\sigma_k^-=\id_{c_k}$.
Hence $\Map(c_k,C)$ is a retract of $\Map(c_n,C)$, so every higher homotopy group of $\Map(c_k,C)$ vanishes and $\Map(c_k,C)$ is discrete.
Therefore, for every $0\leq k\leq n$, the space $\Map(c_k,C)$ is discrete.
Now assume that for every $0\leq k\leq n$, the space $\Map(c_k,C)$ is discrete.
The full subcategory of objects $D\in\Catn{n}$ with $\Map(D,C)$ discrete contains all globes $c_0,\ldots,c_n$ and is closed under small colimits \cite[{Corollary~7.3.8.7, \href{https://kerodon.net/tag/06TJ}{Tag\nobreakspace 06TJ}}]{Lur18}.
By weak generation \cite[{\S7, Axiom~C.2}]{BSP21} (\lk{theorem.A.3.6}{Theorem\nobreakspace A.3.6\null }), this full subcategory equals $\Catn{n}$, so $C$ is $0$-truncated.
\end{proof}

\begin{corollary}[Pasting is tested on top cells]
\label{cor:pcpd-top-globe-test}
Let $n\geq1$ and let $X\in\Cpd_n$ satisfy $X_{\leq n-1}\in\Cpd_{n-1}^{\mathrm{paste}}$.
Then $X\in\Cpd_n^{\mathrm{paste}}$ if and only if $\Map(c_n,\Free X)$ is discrete.
\end{corollary}
\begin{proof}[prf:pcpd-top-globe-test]
By \lk{theorem.A.3.10}{Theorem\nobreakspace A.3.10\null }, $\Free X$ is gaunt if and only if $\Free X$ is $0$-truncated in $\Catn{n}$.
Since $X_{\leq n-1}\in\Cpd_{n-1}^{\mathrm{paste}}$, for every $0\leq k<n$ the space $\Map(c_k,\Free X)\simeq\Map(c_k,\Free X_{\leq n-1})$ (\lk{corollary.2.4.1}{Corollary\nobreakspace 2.4.1\null }) is discrete by \lk{theorem.A.3.10}{Theorem\nobreakspace A.3.10\null } and \lk{lemma.6.1.4}{Lemma\nobreakspace 6.1.4\null }.
Hence \lk{lemma.6.1.4}{Lemma\nobreakspace 6.1.4\null } shows that $X\in\Cpd_n^{\mathrm{paste}}$ if and only if $\Map(c_n,\Free X)$ is discrete.
\end{proof}

\begin{lemma}[Skeleta of pasting computads are pasting]
\label{lem:pcpd-gaunt-truncation}
Let $n\geq0$ and let $X\in\Cpd_n^{\mathrm{paste}}$.
Then for every $0\leq k\leq n$, we have $X_{\leq k}\in\Cpd_k^{\mathrm{paste}}$ and $\Gen_k(X)$ is discrete.
Hence $X$ is discrete (\lk{definition.2.6.5}{Definition\nobreakspace 2.6.5\null }).
\end{lemma}
\begin{proof}[prf:pcpd-gaunt-truncation]
Let $0\leq k\leq n$.
By \lk{theorem.A.3.10}{Theorem\nobreakspace A.3.10\null }, $\Free X$ is $0$-truncated in $\Catn{n}$.
Since $(-)_{\leq k}\colon\Catn{n}\to\Catn{k}$ is a right adjoint (\lk{section*.54}{Proposition\nobreakspace 1.1.24\null \nobreakspace\textup{{\textup  {(i)}}\null }}), it preserves $0$-truncated objects \cite[{Remark~7.1.4.10, \href{https://kerodon.net/tag/05EP}{Tag\nobreakspace 05EP}}]{Lur18}.
Hence $\Free(X_{\leq k})\simeq(\Free X)_{\leq k}$ (\lk{corollary.2.4.1}{Corollary\nobreakspace 2.4.1\null }) is $0$-truncated, so it is gaunt by \lk{theorem.A.3.10}{Theorem\nobreakspace A.3.10\null } and $X_{\leq k}\in\Cpd_k^{\mathrm{paste}}$.
Because $\gamma_{X_{\leq k}}\colon\Gen_k(X)\to\Map(c_k,\Free X_{\leq k})$ is a monomorphism (\lk{proposition.2.5.3}{Proposition\nobreakspace 2.5.3\null }) into a discrete space (\lk{lemma.6.1.4}{Lemma\nobreakspace 6.1.4\null }), $\Gen_k(X)$ is discrete \cite[{Corollary~4.7.2.12, \href{https://kerodon.net/tag/05FN}{Tag\nobreakspace 05FN}}]{Lur18}.
\end{proof}

\begin{lemma}[Mapping spaces into computads with pasting lower skeleton]
\label{lem:pcpd-mapping-spaces}
Let $n\geq0$, and let $Y\in\Cpd_n$ have $\Gen_n(Y)$ discrete and, when $n\geq1$, $Y_{\leq n-1}\in\Cpd_{n-1}^{\mathrm{paste}}$.
Then $Y$ is $0$-truncated in $\Cpd_n$, and for every $Z\in\Cpd_n$ the map $f\mapsto(\pi_0\Gen_j(f))_{0\leq j\leq n}$ gives an injection of discrete sets
\[
  \Map_{\Cpd_n}(Z,Y)\hookrightarrow\prod_{j=0}^n\Hom_{\Set}\bigl(\pi_0\Gen_j(Z),\pi_0\Gen_j(Y)\bigr).
\]
A family $(g_j)_{0\leq j\leq n}$ lies in the image if and only if, recursively for every $1\leq j\leq n$, the morphism $g_{\leq j-1}\colon Z_{\leq j-1}\to Y_{\leq j-1}$ determined by $(g_0,\ldots,g_{j-1})$ satisfies
\[
  \pi_0\partial_j^Y\circ g_j=\pi_0\bigl(\Free(g_{\leq j-1})_*\circ\partial_j^Z\bigr)
\]
as functions $\pi_0\Gen_j(Z)\to\Map(\partial c_j,\Free Y_{\leq j-1})$.
\end{lemma}
\begin{proof}[prf:pcpd-mapping-spaces]
We induct on $n\geq0$.
For $n=0$, the equivalence
\begin{equations*}[rCl]
  \Map_{\Cpd_0}(Z,Y)&=&\Map_{\Spa}\bigl(\Gen_0(Z),\Gen_0(Y)\bigr)\\
  &\simeq&\Hom_{\Set}\bigl(\pi_0\Gen_0(Z),\pi_0\Gen_0(Y)\bigr)
\end{equations*}
proves the claim.
For $n\geq1$, assume $Y_{\leq n-1}\in\Cpd_{n-1}^{\mathrm{paste}}$ and $\Gen_n(Y)$ is discrete.
By \lk{lemma.6.1.6}{Lemma\nobreakspace 6.1.6\null }, $Y_{\leq n-1}$ satisfies the hypothesis in dimension $n-1$.
Moreover, $\Free Y_{\leq n-1}$ is $0$-truncated (\lk{theorem.A.3.10}{Theorem\nobreakspace A.3.10\null }), so $\Map(\partial c_n,\Free Y_{\leq n-1})$ is discrete; since $\Gen_n(Y)$ is discrete, all three spaces in the pullback of \lk{equation.2.1}{Equation\nobreakspace 2.1\null } (\lk{lemma.2.1.3}{Lemma\nobreakspace 2.1.3\null }),
\begin{equations*}[rL]
  \Map_{\Cpd_n}(Z,Y)
  &\simeq\Map_{\Cpd_{n-1}}(Z_{\leq n-1},Y_{\leq n-1})\\
  &\qquad\mathop{\times}_{\Map(\Gen_n(Z),\,\Map(\partial c_n,\Free Y_{\leq n-1}))}
  \Map\bigl(\Gen_n(Z),\Gen_n(Y)\bigr),
\end{equations*}
are discrete.
Thus $\Map_{\Cpd_n}(Z,Y)$ is discrete, so $Y$ is $0$-truncated in $\Cpd_n$.
By the induction hypothesis, $\Map_{\Cpd_n}(Z,Y)$ embeds into $\Map_{\Cpd_{n-1}}(Z_{\leq n-1},Y_{\leq n-1})\times\Hom_{\Set}(\pi_0\Gen_n(Z),\pi_0\Gen_n(Y))$ as the subset of pairs $(g_{\leq n-1},g_n)$ satisfying $\pi_0\partial_n^Y\circ g_n=\pi_0(\Free(g_{\leq n-1})_*\circ\partial_n^Z)$.
This completes the induction.
\end{proof}

By \lk{lemma.6.1.6}{Lemma\nobreakspace 6.1.6\null }, every pasting $n$-computad satisfies the hypothesis of \lk{lemma.6.1.7}{Lemma\nobreakspace 6.1.7\null }.

\begin{definition}[Homotopy polygraphs]
\label{def:pcpd-homotopy-polygraphs}
Let $n\geq0$, and regard the free strict $k$-categories $\Free_{\Pol_k}(K_{\leq k})$ of \lk{definition.6.1.2}{Definition\nobreakspace 6.1.2\null } ($0\leq k\leq n$) as objects of $\Catn{k}$ via \lk{section*.533}{Lemma\nobreakspace 6.1.3\null \nobreakspace\textup{{\textup  {(iv)}}\null }} and \lk{theorem.A.3.10}{Theorem\nobreakspace A.3.10\null }.
Following Chanavat \cite[{Definition~3.10}]{Cha26}, define the full subcategory $\Pol_n^{\mathrm{htpy}}\hookrightarrow\Pol_n$ of \emph{homotopy $n$-polygraphs} inductively: $\Pol_0^{\mathrm{htpy}}=\Pol_0=\Set$; for $n\geq1$, an object $K\in\Pol_n$ belongs to $\Pol_n^{\mathrm{htpy}}$ if $K_{\leq n-1}\in\Pol_{n-1}^{\mathrm{htpy}}$ and the defining pushout square
\[
  \dg{71}{188.14551pt}{29.31508pt}{29.31508pt}
\]
is a pushout square in $\Catn{n}$ under $\Gaunt_n\hookrightarrow\Catn{n}$.
\end{definition}

\begin{lemma}[Comparison of homotopy-polygraph conventions]
\label{lem:pcpd-homotopy-polygraph-comparison}
Let $n\geq0$.
\begin{enumerate}[label=\textup{(\roman*)}]
  \item\ilb{item:pcpd-homotopy-polygraph-comparison-condition}
    A strict $n$-polygraph $K\in\Pol_n$ is a homotopy $n$-polygraph (\lk{definition.6.1.8}{Definition\nobreakspace 6.1.8\null }) if and only if, for every $1\leq k\leq n$, the $\Theta_n$-nerve of the skeletal pushout square of $K_{\leq k}$ in \lk{definition.6.1.2}{Definition\nobreakspace 6.1.2\null } is a pushout in $\Seg(\Theta_n)$ (\cite[{Definition~3.10}]{Cha26}).
  \item\ilb{item:pcpd-homotopy-polygraph-comparison-dimension-independence-polygraphs}
    For every $N\geq n$, the canonical inclusion $\Catn{n}\hookrightarrow\Catn{N}$ preserves and reflects the defining pushout condition of \lk{definition.6.1.8}{Definition\nobreakspace 6.1.8\null }.
\end{enumerate}
\end{lemma}
\begin{proof}[prf:pcpd-homotopy-polygraph-comparison]
\emph{Assertion~\lk{section*.540}{\textup{{\textup  {(ii)}}\null }}.}
The inclusion $\Catn{n}\hookrightarrow\Catn{N}$ is fully faithful and preserves small colimits (\lk{section*.54}{Proposition\nobreakspace 1.1.24\null \nobreakspace\textup{{\textup  {(i)}}\null }}, \lk{section*.70}{Lemma\nobreakspace 1.1.29\null \nobreakspace\textup{{\textup  {(i)}}\null }}).
It therefore preserves and reflects pushouts.

\emph{Assertion~\lk{section*.539}{\textup{{\textup  {(i)}}\null }}.}
Fix $K\in\Pol_n$ and $1\leq k\leq n$.
Put $B=\Free_{\Pol_{k-1}}(K_{\leq k-1})$, $E=E_k(K)$, and $F_k=\Free_{\Pol_k}(K_{\leq k})$.
Let $\pi\colon E\to\Map(\partial c_k,B)$ be the attaching map (\lk{definition.6.1.2}{Definition\nobreakspace 6.1.2\null }).
Write $Q=B[\pi]$ for the categorical attachment in $\Catn{k}$ and $c\colon Q\to F_k$ for the map induced by the skeletal square.
That square is a pushout in $\Catn{k}$ if and only if $c$ is an equivalence.

All corners of the strict skeletal square are gaunt.
For $B$ and $F_k$ this is \lk{section*.533}{Lemma\nobreakspace 6.1.3\null \nobreakspace\textup{{\textup  {(iv)}}\null }}.
The globes $c_k$ and $\partial c_k$ are gaunt (\lk{theorem.A.3.10}{Theorem\nobreakspace A.3.10\null }, \lk{section*.58}{Lemma\nobreakspace 1.1.27\null \nobreakspace\textup{{\textup  {(ii)}}\null }}).
For $A\in\{\partial c_k,c_k\}$ and $0\leq j\leq k$, evaluating \lk{lemma.2.3.1}{Lemma\nobreakspace 2.3.1\null } at $1^j0^{k-j}$ (\lk{theorem.A.3.6}{Theorem\nobreakspace A.3.6\null }) gives $\Map(c_j,E\times A)\simeq E\times\Map(c_j,A)$, which is discrete.
Hence $E\times A$ is gaunt (\lk{lemma.6.1.4}{Lemma\nobreakspace 6.1.4\null }, \lk{theorem.A.3.10}{Theorem\nobreakspace A.3.10\null }).
The set-valued $\Theta_n$-nerves of these corners in Chanavat's convention therefore agree with the restricted nerves (\cite[{Definition~2.28}]{Cha26}, \lk{proposition.A.3.18}{Proposition\nobreakspace A.3.18\null }).

The functor $A\mapsto(\iota_{k,n}A)_{\leq\bullet}$ carries the attachment square defining $Q$ to a pushout of flags (\lk{section*.165}{Lemma\nobreakspace 2.4.5\null \nobreakspace\textup{{\textup  {(i)}}\null }}).
Since $\check{\mathbf c}$ is an equivalence and $\check{\mathbf c}\circ(-)_{\leq\bullet}\simeq N_{\Theta_n}$ (\lk{section*.520}{Theorem\nobreakspace 5.3.28\null \nobreakspace\textup{{\textup  {(i)}}\null }}, \lk{section*.522}{Theorem\nobreakspace 5.3.28\null \nobreakspace\textup{{\textup  {(iii)}}\null }}), $N_{\Theta_n}(\iota_{k,n}Q)$ is the pushout of the $\Theta_n$-nerve span.
The comparison to $N_{\Theta_n}(\iota_{k,n}F_k)$ is $N_{\Theta_n}(\iota_{k,n}c)$.
The canonical flag functor is fully faithful (\lk{section*.163}{Lemma\nobreakspace 2.4.4\null \nobreakspace\textup{{\textup  {(ii)}}\null }}), so $N_{\Theta_n}\circ\iota_{k,n}$ is fully faithful.
Thus $N_{\Theta_n}(\iota_{k,n}c)$ is an equivalence exactly when $c$ is an equivalence.
This is Chanavat's pushout condition for the $k$-skeleton in ambient dimension $n$ \cite[{Definition~3.10}]{Cha26}.
For the $0$-skeleton the condition always holds: every $T\in\Theta_n$ is nonempty and connected, so the $\Theta_n$-nerve of the set $K_{\leq0}$ is the pointwise coproduct of $K_{\leq0}$ copies of the terminal presheaf, which is a Segal presheaf.
\end{proof}

\begin{notation}[Labelling stabilizers]
\label{not:pcpd-labelling-stabilizer}
Let $n\geq0$, let $0\leq k\leq n$, let $X\in\Cpd_n$, and let $P\in\Mol_k$.
For an $X$-labelling $f\in X(P)=\Map_{\Cpd_k}(\Gen P,X_{\leq k})$, write
\[
  \operatorname{Stab}_{\Aut_{\Mol_k}(P)}(f):=\fib_f\bigl(\Aut_{\Mol_k}(P)\xrightarrow{\ \cdot f\ }X(P)\bigr)
\]
for the homotopy stabilizer of $f$ under the left action $g\cdot f:=f\circ\Gen(g^{-1})$ of $\Aut_{\Mol_k}(P)$ on $X(P)$.
\end{notation}

\begin{lemma}[Discreteness of homotopy orbits]
\label{lem:pcpd-homotopy-orbit-stabilizers}
Let $H$ be a grouplike space acting on a space $Y$, and for every $f\in Y$ set $\operatorname{Stab}_H(f):=\fib_f(H\xrightarrow{\cdot f}Y)$ and write $[f]\in Y_{hH}$ for its image.
\begin{enumerate}[label=\textup{(\roman*)}]
  \item\ilb{item:pcpd-homotopy-orbit-stabilizers-loops}
    For every $f\in Y$, there is an equivalence $\Omega_{[f]}(Y_{hH})\simeq\operatorname{Stab}_H(f)$.
    Consequently, $Y_{hH}$ is discrete if and only if $\operatorname{Stab}_H(f)\simeq\ast$ for every $f\in Y$.
  \item\ilb{item:pcpd-homotopy-orbit-stabilizers-discrete}
    Assume that $Y$ is discrete.
    Then for every $f\in Y$, the path component of $[f]$ in $Y_{hH}$ is equivalent to $B\operatorname{Stab}_H(f)$.
    Moreover, $\operatorname{Stab}_H(f)\simeq\ast$ if and only if $H$ is discrete and the orbit map $\pi_0(H)\to\pi_0(Y)$, $h\mapsto h\cdot f$, is injective.
\end{enumerate}
\end{lemma}
\begin{proof}[prf:pcpd-homotopy-orbit-stabilizers]
\emph{Assertion~\lk{section*.542}{\textup{{\textup  {(i)}}\null }}.}
Fix $f\in Y$.
Rotating the fibre sequence $Y\to Y_{hH}\to BH$ at $f$ yields the fibre sequence
\[
  \Omega_{[f]}(Y_{hH})\longrightarrow H\xrightarrow{\ \cdot f\ }Y,
\]
and therefore $\Omega_{[f]}(Y_{hH})\simeq\operatorname{Stab}_H(f)$.
Because $Y\to Y_{hH}$ is surjective on $\pi_0$, the space $Y_{hH}$ is discrete if and only if $\Omega_{[f]}(Y_{hH})\simeq\ast$ for every $f\in Y$, which is equivalent to $\operatorname{Stab}_H(f)\simeq\ast$ for every $f\in Y$.

\emph{Assertion~\lk{section*.543}{\textup{{\textup  {(ii)}}\null }}.}
Assume that $Y$ is discrete and fix $f\in Y$.
Then $\operatorname{Stab}_H(f)$ is the union of the components of $H$ that fix $f$, a grouplike subspace of $H$.
By \lk{section*.542}{\textup{{\textup  {(i)}}\null }}, the loop map $\Omega_{[f]}(Y_{hH})\to H$ of $Y_{hH}\to BH$ is an equivalence of grouplike spaces onto $\operatorname{Stab}_H(f)$.
Hence the path component of $[f]$ in $Y_{hH}$ is equivalent to $B\operatorname{Stab}_H(f)$.

Translation identifies every component of $H$ with the unit component.
Hence $\operatorname{Stab}_H(f)\simeq\ast$ if and only if $H$ is discrete and only the unit of $\pi_0(H)$ fixes $f$.
Since $g\cdot f=h\cdot f$ if and only if $h^{-1}g$ fixes $f$, the second condition says that $\pi_0(H)\to\pi_0(Y)$, $h\mapsto h\cdot f$, is injective.
\end{proof}

For every $X\in\Cpd_n$ and every $0\leq k\leq n$, the homotopy-orbit formula of \lk{section*.270}{Proposition\nobreakspace 3.1.19\null \nobreakspace\textup{{\textup  {(ii)}}\null }} identifies the $k$-cells of $\Free X$ with the $\infty$-groupoid of $X$-labelled $k$-molecules and their symmetries, whose loop spaces are the labelling stabilizers of \lk{notation.6.1.10}{Notation\nobreakspace 6.1.10\null } (\lk{lemma.6.1.11}{Lemma\nobreakspace 6.1.11\null }).
The Pasting Theorem reads off from this decomposition the molecular characterization of pasting computads and identifies them with homotopy polygraphs (\lk{definition.6.1.8}{Definition\nobreakspace 6.1.8\null }).

\begin{theorem}[The Pasting Theorem]
\label{thm:pcpd-strictness}
Let $n\geq0$.
\begin{enumerate}[label=\textup{(\roman*)}]
  \item\ilb{item:pcpd-strictness-molecular-characterization}
    \emph{Molecular characterization.}
    For a computad $X\in\Cpd_n$, the following conditions are equivalent:
    \begin{enumerate}[label=\textup{(\alph*)}]
      \item\ilb{item:pcpd-strictness-pasting-computad-condition}
        $X$ is a pasting $n$-computad (\lk{definition.6.1.1}{Definition\nobreakspace 6.1.1\null });
      \item\ilb{item:pcpd-strictness-contractible-stabilizers-molecular-labelings}
        for every $0\leq k\leq n$, every $k$-molecule $P\in\Mol_k$, and every labelling $f\in X(P)$, the labelling stabilizer $\operatorname{Stab}_{\Aut_{\Mol_k}(P)}(f)$ (\lk{notation.6.1.10}{Notation\nobreakspace 6.1.10\null }) is contractible;
      \item\ilb{item:pcpd-strictness-discrete-free-actions-molecular-labelings}
        $X$ is $0$-truncated in $\Cpd_n$, and for every $0\leq k\leq n$ and every $P\in\Mol_k$ with $X(P)\neq\varnothing$, the automorphism space $\Aut_{\Mol_k}(P)$ is discrete and acts freely on the discrete set $X(P)$.
    \end{enumerate}
    Conditions \lk{section*.547}{\textup{{\textup  {(i)}}\null }\nobreakspace \textup{{\textup  {(b)}}\null }} and \lk{section*.548}{\textup{{\textup  {(i)}}\null }\nobreakspace \textup{{\textup  {(c)}}\null }} remain equivalent to \lk{section*.546}{\textup{{\textup  {(i)}}\null }\nobreakspace \textup{{\textup  {(a)}}\null }} when restricted to $k=n$.
  \item\ilb{item:pcpd-strictness-equivalence-homotopy-polygraphs}
    \emph{Equivalence with homotopy polygraphs.}
    For every pasting $n$-computad $X\in\Cpd_n^{\mathrm{paste}}$, there is a homotopy $n$-polygraph $X^{\mathrm{str}}\in\Pol_n^{\mathrm{htpy}}$ with $E_k(X^{\mathrm{str}})=\pi_0\Gen_k(X)$ ($0\leq k\leq n$) and a natural equivalence $\alpha_X\colon\Free X\xrightarrow{\simeq}\Free_{\Pol_n}(X^{\mathrm{str}})$ in $\Catn{n}$ intertwining the attaching maps $\partial_k$ on $\pi_0$.
    This assignment defines an equivalence of ordinary categories
    \[
      (-)^{\mathrm{str}}\colon\Cpd_n^{\mathrm{paste}}\xrightarrow{\ \simeq\ }\Pol_n^{\mathrm{htpy}}.
    \]
    In particular, a strict $n$-polygraph $K\in\Pol_n$ is a homotopy $n$-polygraph if and only if $K\cong X^{\mathrm{str}}$ for a pasting $n$-computad $X\in\Cpd_n^{\mathrm{paste}}$, unique up to equivalence.
\end{enumerate}
\end{theorem}
\begin{proof}[prf:pcpd-strictness]
\emph{Assertion~\lk{section*.545}{\textup{{\textup  {(i)}}\null }}.}
For every $X\in\Cpd_n$ and every $0\leq k\leq n$, \lk{corollary.2.4.1}{Corollary\nobreakspace 2.4.1\null } and \lk{section*.270}{Proposition\nobreakspace 3.1.19\null \nobreakspace\textup{{\textup  {(ii)}}\null }} give the equivalences
\begin{equation}\label{eq:pcpd-cell-orbits}
  \Map(c_k,\Free X)\simeq\Map(c_k,\Free X_{\leq k})
  \simeq\coprod_{[P]\in\pi_0\Mol_k^{\simeq}}X(P)_{h\Aut_{\Mol_k}(P)}.
\end{equation}
Applying \lk{section*.542}{Lemma\nobreakspace 6.1.11\null \nobreakspace\textup{{\textup  {(i)}}\null }} to each summand of \lk{equation.6.1}{Equation\nobreakspace 6.1\null } together with \lk{theorem.A.3.10}{Theorem\nobreakspace A.3.10\null } and \lk{lemma.6.1.4}{Lemma\nobreakspace 6.1.4\null } proves \lk{section*.546}{\textup{{\textup  {(i)}}\null }\nobreakspace \textup{{\textup  {(a)}}\null }}$\Leftrightarrow$\lk{section*.547}{\textup{{\textup  {(i)}}\null }\nobreakspace \textup{{\textup  {(b)}}\null }}, both for all $0\leq k\leq n$ and for $k=n$ alone.

For \lk{section*.546}{\textup{{\textup  {(i)}}\null }\nobreakspace \textup{{\textup  {(a)}}\null }}$\Rightarrow$\lk{section*.548}{\textup{{\textup  {(i)}}\null }\nobreakspace \textup{{\textup  {(c)}}\null }}, suppose $X\in\Cpd_n^{\mathrm{paste}}$ and fix $0\leq k\leq n$ and $P\in\Mol_k$.
Then $X$ is $0$-truncated in $\Cpd_n$ (\lk{lemma.6.1.6}{Lemma\nobreakspace 6.1.6\null }, \lk{lemma.6.1.7}{Lemma\nobreakspace 6.1.7\null }).
Under $\Cpd_k\hookrightarrow\Cpd_n$, \lk{notation.2.1.4}{Notation\nobreakspace 2.1.4\null } and \lk{lemma.2.1.7}{Lemma\nobreakspace 2.1.7\null } give the equivalence
\[
  X(P)\simeq\Map_{\Cpd_n}(\Gen P,X),
\]
so $X(P)$ is discrete.
Applying \lk{section*.543}{Lemma\nobreakspace 6.1.11\null \nobreakspace\textup{{\textup  {(ii)}}\null }} to the action of $\Aut_{\Mol_k}(P)$ on $X(P)$ and quantifying over all $f\in X(P)$ yields \lk{section*.546}{\textup{{\textup  {(i)}}\null }\nobreakspace \textup{{\textup  {(a)}}\null }}$\Rightarrow$\lk{section*.548}{\textup{{\textup  {(i)}}\null }\nobreakspace \textup{{\textup  {(c)}}\null }} for every $0\leq k\leq n$, as well as \lk{section*.548}{\textup{{\textup  {(i)}}\null }\nobreakspace \textup{{\textup  {(c)}}\null }}$\Rightarrow$\lk{section*.547}{\textup{{\textup  {(i)}}\null }\nobreakspace \textup{{\textup  {(b)}}\null }} already at $k=n$.

\emph{Assertion~\lk{section*.549}{\textup{{\textup  {(ii)}}\null }}.}
We construct by induction on $0\leq k\leq n$ an equivalence of ordinary categories $S_k\colon\Cpd_k^{\mathrm{paste}}\xrightarrow{\simeq}\Pol_k^{\mathrm{htpy}}$ with $E_j(S_kX)=\pi_0\Gen_j(X)$ ($0\leq j\leq k$), together with a natural equivalence $\alpha_k\colon\Free\xrightarrow{\simeq}\Free_{\Pol_k}\circ S_k$ of functors $\Cpd_k^{\mathrm{paste}}\to\Gaunt_k\hookrightarrow\Catn{k}$ intertwining the attaching maps on $\pi_0$; for $k=n$ we set $X^{\mathrm{str}}:=S_n(X)$ and $\alpha_X:=\alpha_n(X)$.
For $k=0$, every $X\in\Cpd_0^{\mathrm{paste}}$ is the discrete space $\Free X=\Gen_0(X)$ (\lk{lemma.6.1.6}{Lemma\nobreakspace 6.1.6\null }), so $S_0:=\pi_0\Gen_0$ and $\alpha_0(X)\colon\Gen_0(X)\xrightarrow{\simeq}\pi_0\Gen_0(X)$ will do.
Let $k\geq1$.

\emph{Step~1: the categories of attachments agree.}
Let $\cA\subseteq\Cpd_k$ be the full subcategory on the $X$ with $X_{\leq k-1}\in\Cpd_{k-1}^{\mathrm{paste}}$ and $\Gen_k(X)$ discrete, and let $\cB\subseteq\Pol_k$ be the full subcategory on the $K$ with $K_{\leq k-1}\in\Pol_{k-1}^{\mathrm{htpy}}$.
The category $\cA$ is ordinary by \lk{lemma.6.1.7}{Lemma\nobreakspace 6.1.7\null }.
For $C\in\Cpd_{k-1}^{\mathrm{paste}}$, the space $\Map(\partial c_k,\Free C)$ is discrete, and $\alpha_{k-1}$ identifies it, naturally in $C$, with $\Hom_{\StrCat_{k-1}}(\partial c_k,\Free_{\Pol_{k-1}}(S_{k-1}C))$, the boundary $\partial c_k$ being the strict boundary $\partial c_k^{\mathrm{str}}$ (\lk{theorem.A.3.10}{Theorem\nobreakspace A.3.10\null }, \lk{section*.58}{Lemma\nobreakspace 1.1.27\null \nobreakspace\textup{{\textup  {(ii)}}\null }}).
By \lk{definition.2.1.2}{Definition\nobreakspace 2.1.2\null }, $\cA$ is the pullback of $\ev_1\colon\Fun([1],\Set)\to\Set$ along $C\mapsto\Map(\partial c_k,\Free C)$ on $\Cpd_{k-1}^{\mathrm{paste}}$; by \lk{definition.6.1.2}{Definition\nobreakspace 6.1.2\null }, $\cB$ is the pullback of $\ev_1$ along $K\mapsto\Hom_{\StrCat_{k-1}}(\partial c_k,\Free_{\Pol_{k-1}}K)$ on $\Pol_{k-1}^{\mathrm{htpy}}$.
Hence $S_{k-1}$ and $\alpha_{k-1}$ induce an equivalence
\[
  S\colon\cA\xrightarrow{\ \simeq\ }\cB,
  \qquad
  X\longmapsto\bigl(S_{k-1}(X_{\leq k-1}),\,\pi_0\Gen_k(X),\,\pi_0\bigl((\alpha_{k-1})_*\circ\partial_k^X\bigr)\bigr).
\]

\emph{Step~2: the strict realization is the gaunt reflection.}
Let $X\in\cA$ and put $K=S(X)$ and $E=E_k(K)\simeq\Gen_k(X)$.
Let $A\in\{\partial c_k,c_k\}$, which is gaunt (\lk{theorem.A.3.10}{Theorem\nobreakspace A.3.10\null }, \lk{section*.58}{Lemma\nobreakspace 1.1.27\null \nobreakspace\textup{{\textup  {(ii)}}\null }}).
For $0\leq j\leq k$, evaluating \lk{lemma.2.3.1}{Lemma\nobreakspace 2.3.1\null } at $1^j0^{k-j}$ (\lk{theorem.A.3.6}{Theorem\nobreakspace A.3.6\null }) gives $\Map(c_j,E\times A)\simeq E\times\Map(c_j,A)$, which is discrete.
Hence $E\times A$ is gaunt (\lk{lemma.6.1.4}{Lemma\nobreakspace 6.1.4\null }, \lk{theorem.A.3.10}{Theorem\nobreakspace A.3.10\null }).
The strict product $E\times A^{\mathrm{str}}$ is gaunt as well, because every invertible cell projects to an identity in both factors.
Both are therefore the product of $E$ and $A$ in the common full subcategory $\Gaunt_k$.
Thus $\alpha_{k-1}$ identifies the attaching span of $\Free X$ (\lk{definition.2.1.2}{Definition\nobreakspace 2.1.2\null }) with the span defining $\Free_{\Pol_k}(K)$, as spans in $\Gaunt_k$.
The strict pushout $\Free_{\Pol_k}(K)$ is gaunt (\lk{section*.533}{Lemma\nobreakspace 6.1.3\null \nobreakspace\textup{{\textup  {(iv)}}\null }}), hence is the pushout of this span in the full subcategory $\Gaunt_k\subseteq\StrCat_k$.
Since $\Gaunt_k\subseteq\Catn{k}$ is full (\lk{theorem.A.3.10}{Theorem\nobreakspace A.3.10\null }), for every $D\in\Gaunt_k$ both $\Map(\Free X,D)$ and $\Hom(\Free_{\Pol_k}(K),D)$ are the pullback of the mapping sets from the span into $D$.
Hence the cocone comparison $\alpha(X)\colon\Free X\to\Free_{\Pol_k}(K)$ exhibits $\Free_{\Pol_k}(K)$ as the reflection of $\Free X$ into $\Gaunt_k$, naturally in $X\in\cA$.
Consequently $\alpha(X)$ is an equivalence if and only if $\Free X$ is gaunt, that is, $X\in\Cpd_k^{\mathrm{paste}}$ (\lk{definition.6.1.1}{Definition\nobreakspace 6.1.1\null }).
Since $\Free X$ is the pushout of the span in $\Catn{k}$, $\alpha(X)$ is also an equivalence if and only if the strict square is a pushout in $\Catn{k}$, that is, $K\in\Pol_k^{\mathrm{htpy}}$ (\lk{definition.6.1.8}{Definition\nobreakspace 6.1.8\null }).

\emph{Step~3: restriction to pasting computads.}
Every $X\in\Cpd_k^{\mathrm{paste}}$ lies in $\cA$ (\lk{lemma.6.1.6}{Lemma\nobreakspace 6.1.6\null }), and every $K\in\Pol_k^{\mathrm{htpy}}$ lies in $\cB$.
By Step~2, $S$ restricts to an equivalence $S_k\colon\Cpd_k^{\mathrm{paste}}\xrightarrow{\simeq}\Pol_k^{\mathrm{htpy}}$, and $\alpha$ restricts to a natural equivalence $\alpha_k\colon\Free\xrightarrow{\simeq}\Free_{\Pol_k}\circ S_k$.
This completes the induction.
At $k=n$, essential surjectivity and full faithfulness of $S_n$ give the final sentence of \lk{section*.549}{\textup{{\textup  {(ii)}}\null }}.
\end{proof}

\begin{lemma}[Strict and $\infty$-categorical degrees coincide]
\label{lem:pcpd-strict-degree}
Let $n\geq1$, let $X\in\Cpd_n^{\mathrm{paste}}$, let $1\leq k\leq n$, and let $w\colon\pi_0\Gen_k(X)\to\N$ be a weight function.
Under the equivalence $\alpha_{X_{\leq k}}\colon\Free(X_{\leq k})\xrightarrow{\simeq}\Free_{\Pol_k}(X_{\leq k}^{\mathrm{str}})$ of \lk{section*.549}{Theorem\nobreakspace 6.1.12\null \nobreakspace\textup{{\textup  {(ii)}}\null }}, the strict weighted degree functor $\deg_w^{\mathrm{str}}\colon\Free_{\Pol_k}(X_{\leq k}^{\mathrm{str}})\to\Bdeloop{k}\N$ of \lk{section*.532}{Lemma\nobreakspace 6.1.3\null \nobreakspace\textup{{\textup  {(iii)}}\null }} corresponds to the functor $F_w\colon\Free(X_{\leq k})\to\Bdeloop{k}\N$ of \lk{lemma.2.4.14}{Lemma\nobreakspace 2.4.14\null }, which induces $\deg_w$ on $k$-cells (\lk{definition.2.4.15}{Definition\nobreakspace 2.4.15\null }).
\end{lemma}
\begin{proof}[prf:pcpd-strict-degree]
By \lk{definition.2.3.11}{Definition\nobreakspace 2.3.11\null } and \lk{lemma.2.3.12}{Lemma\nobreakspace 2.3.12\null }, the object $\Bdeloop{k}\N\in\Catn{k}$ represented by $G_{\N}$ satisfies $(\Bdeloop{k}\N)_{\leq k-1}\simeq\{\bullet\}$, $\Map(c_k,\Bdeloop{k}\N)\simeq\N$, $1_y=0$, and $z\circ_iy=z+y$.
Since $\Map(c_k,\Bdeloop{k}\N)\simeq\N$ is discrete, $\Bdeloop{k}\N$ is $0$-truncated (\lk{lemma.6.1.4}{Lemma\nobreakspace 6.1.4\null }), hence gaunt (\lk{theorem.A.3.10}{Theorem\nobreakspace A.3.10\null }), and identifies in $\Gaunt_k\hookrightarrow\StrCat_k$ with the strict $k$-category $\Bdeloop{k}\N$ of \lk{lemma.6.1.3}{Lemma\nobreakspace 6.1.3\null }.
Under $\alpha_{X_{\leq k}}\colon\Free(X_{\leq k})\xrightarrow{\simeq}\Free_{\Pol_k}(X_{\leq k}^{\mathrm{str}})$, both $\deg_w^{\mathrm{str}}\circ\alpha_{X_{\leq k}}$ and $F_w$ are functors $\Free(X_{\leq k})\to\Bdeloop{k}\N$ with value $w$ on the discrete space $\Gen_k(X)\simeq\pi_0\Gen_k(X)$ (\lk{lemma.6.1.6}{Lemma\nobreakspace 6.1.6\null }).
They therefore coincide by uniqueness in \lk{lemma.2.4.14}{Lemma\nobreakspace 2.4.14\null }.
\end{proof}

\begin{corollary}[Discrete $1$-computads are pasting]
\label{cor:pcpd-dim-one-pasting}
Every discrete $1$-computad (\lk{definition.2.6.5}{Definition\nobreakspace 2.6.5\null }) is a pasting $1$-computad.
Consequently, $\Cpd_1^{\mathrm{paste}}\simeq\Pol_1^{\mathrm{htpy}}=\Pol_1$.
\end{corollary}
\begin{proof}[prf:pcpd-dim-one-pasting]
Let $X\in\Cpd_1$ be discrete.
Then $X_{\leq0}=\Gen_0(X)$ lies in $\Cpd_0^{\mathrm{paste}}$, so $X(P)$ is discrete for every $P\in\Mol_1$ by \lk{lemma.6.1.7}{Lemma\nobreakspace 6.1.7\null }.
Every $P\in\Mol_1$ is equivalent to $[m]$ for some $m\geq0$, with $\Aut_{\Mol_1}([m])\simeq\ast$ (\lk{corollary.3.3.21}{Corollary\nobreakspace 3.3.21\null }), and $\Mol_0\simeq\ast$ (\lk{lemma.3.1.18}{Lemma\nobreakspace 3.1.18\null }).
Hence \lk{equation.6.1}{Equation\nobreakspace 6.1\null } (\lk{section*.270}{Proposition\nobreakspace 3.1.19\null \nobreakspace\textup{{\textup  {(ii)}}\null }}) is discrete for $k=0$ and $k=1$, so $X\in\Cpd_1^{\mathrm{paste}}$ by \lk{theorem.A.3.10}{Theorem\nobreakspace A.3.10\null } and \lk{lemma.6.1.4}{Lemma\nobreakspace 6.1.4\null }.

For the second assertion, \lk{section*.549}{Theorem\nobreakspace 6.1.12\null \nobreakspace\textup{{\textup  {(ii)}}\null }} gives $\Cpd_1^{\mathrm{paste}}\simeq\Pol_1^{\mathrm{htpy}}$.
Let $K\in\Pol_1$.
The discrete $1$-computad $X$ with $\Gen_0(X)=E_0(K)$, $\Gen_1(X)=E_1(K)$, and the attaching maps of $K$ is pasting by the first part, and satisfies $X^{\mathrm{str}}\cong K$.
Hence $K\in\Pol_1^{\mathrm{htpy}}$ by the last sentence of \lk{section*.549}{Theorem\nobreakspace 6.1.12\null \nobreakspace\textup{{\textup  {(ii)}}\null }}, giving $\Pol_1^{\mathrm{htpy}}=\Pol_1$.
\end{proof}

The equality $\Pol_1^{\mathrm{htpy}}=\Pol_1$ recovers the classical identification of the free $\infty$-category on a directed graph with its free category (\cite[{Proposition~1.5.7.3, \href{https://kerodon.net/tag/00J6}{Tag\nobreakspace 00J6}}]{Lur18} and \cite[{Corollary~3.36}]{Cha26}).
Chanavat uses flagged pushouts \cite[{Definition~3.10}]{Cha26}. In dimension one the resulting free categories are gaunt, so completing the flagged free category gives the same attachment as in \lk{section*.549}{Theorem\nobreakspace 6.1.12\null \nobreakspace\textup{{\textup  {(ii)}}\null }}.

\begin{remark}[Freeness, gauntness and comparison with the literature]
\label{rem:pcpd-strictness-literature}
For $n\geq1$, neither freeness nor gauntness of an object of $\Catn{n}$ implies the other.
The computad $S^1\in\Cpd_0\hookrightarrow\Cpd_n$ (\lk{notation.2.1.4}{Notation\nobreakspace 2.1.4\null }) has $\Free S^1\simeq S^1\notin\Gaunt_n$, while the square $c_1\times c_1$ is gaunt and not free (\lk{proposition.4.3.1}{Proposition\nobreakspace 4.3.1\null }).

The pushout condition of \lk{theorem.6.1.12}{Theorem\nobreakspace 6.1.12\null } agrees with Chanavat's \cite[{Definition~3.10}]{Cha26} by \lk{section*.539}{Lemma\nobreakspace 6.1.9\null \nobreakspace\textup{{\textup  {(i)}}\null }}.
Campion states a pasting theorem for torsion-free complexes \cite[{Theorem~5.11}]{Cam23c}.
The printed proof uses \cite[{Lemma~4.13}]{Cam23c}, whose parts (2) and (3) fail for the suspension of the oriented triangle.
We know no counterexample to the theorem.
Chanavat proves a pasting theorem for directed complexes with frame-acyclic molecules \cite[{Theorem~3.17}]{Cha26}.
For directed complexes with a finite loop-free unital basis, \lk{theorem.6.4.5}{Theorem\nobreakspace 6.4.5\null } proves the conclusion of Campion's theorem.
Henry proves an analogue of \lk{equation.6.1}{Equation\nobreakspace 6.1\null } with ordinary orbits, together with a representability criterion \cite[{Theorem~2.3.11 and Lemma~2.3.12}]{Hen19}.
The new content of the strictification clause is a natural strictification functor and the equivalence it induces on pasting computads and homotopy polygraphs.
\end{remark}

By \lk{proposition.6.1.17}{Proposition\nobreakspace 6.1.17\null }, a computad over a pasting computad is pasting as soon as it is $0$-truncated.
In \lk{section.6.3}{Section\nobreakspace 6.3\null } we show more: for every pasting $n$-computad $X$ and every $P\in\Mol_n$ with $X(P)\neq\varnothing$, we have $\Aut_{\Mol_n}(P)\simeq\ast$ (\lk{theorem.6.3.5}{Theorem\nobreakspace 6.3.5\null }).

\begin{lemma}[Truncation of computad maps is detected on generators]
\label{lem:pcpd-truncated-maps-generators}
Let $n\geq0$, let $m\geq-2$ be an integer, and let $f\colon X\to Y$ be a morphism in $\Cpd_n$.
Then $f$ is $m$-truncated in $\Cpd_n$ if and only if, for every $0\leq k\leq n$, the map $\Gen_k(f)$ is $m$-truncated in $\Spa$.
\end{lemma}
\begin{proof}[prf:pcpd-truncated-maps-generators]
By \lk{theorem.3.3.12}{Theorem\nobreakspace 3.3.12\null }, $\Cpd_n\simeq\PSh(\Atom_n)$.
Truncation of presheaf morphisms is detected pointwise: equivalences are pointwise, and so are the iterated diagonals that test $m$-truncation for $m\geq-1$ \cite[{Corollary~7.6.2.27, \href{https://kerodon.net/tag/05FT}{Tag\nobreakspace 05FT}}]{Lur18}.
For $1\leq k\leq n$, the map $\Gen_k(f)$ lies over $(\partial\Mol_k)^{\simeq}$ and restricts over each boundary profile $B$ to $X(\At B)\to Y(\At B)$ (\lk{section*.289}{Lemma\nobreakspace 3.3.9\null \nobreakspace\textup{{\textup  {(ii)}}\null }}).
For every $e\in\Gen_k(Y)$ with profile $B$ and corresponding point $y\in Y(\At B)$, pullback pasting (\cite[{Proposition~7.6.2.40, \href{https://kerodon.net/tag/03FZ}{Tag\nobreakspace 03FZ}}]{Lur18}) gives the equivalence
\[
  \fib_e\bigl(\Gen_k(f)\bigr)\simeq\fib_y\bigl(X(\At B)\to Y(\At B)\bigr).
\]
For $k=0$, evaluation at $c_0$ is $\Gen_0$.
Because these atoms exhaust $\Atom_n$, $f$ is $m$-truncated if and only if $\Gen_k(f)$ is $m$-truncated for every $0\leq k\leq n$.
\end{proof}

\begin{proposition}[Over a pasting computad, pasting, $0$-truncated, and discrete agree]
\label{prop:pcpd-computad-map-reflection}
Let $n\geq0$, let $Y\in\Cpd_n^{\mathrm{paste}}$, and let $f\colon X\to Y$ be a morphism in $\Cpd_n$.
Then the following conditions are equivalent:
\begin{enumerate}[label=\textup{(\roman*)}]
  \item\ilb{item:pcpd-computad-map-reflection-source-pasting}
    $X\in\Cpd_n^{\mathrm{paste}}$;
  \item\ilb{item:pcpd-computad-map-reflection-source-zero-truncated}
    $X$ is $0$-truncated in $\Cpd_n$;
  \item\ilb{item:pcpd-computad-map-reflection-source-discrete}
    $X$ is discrete (\lk{definition.2.6.5}{Definition\nobreakspace 2.6.5\null }).
\end{enumerate}
\end{proposition}
\begin{proof}[prf:pcpd-computad-map-reflection]
Every pasting computad is discrete (\lk{lemma.6.1.6}{Lemma\nobreakspace 6.1.6\null }) and $0$-truncated in $\Cpd_n$ (\lk{lemma.6.1.7}{Lemma\nobreakspace 6.1.7\null }).
This gives \lk{section*.554}{\textup{{\textup  {(i)}}\null }}$\Rightarrow$\lk{section*.555}{\textup{{\textup  {(ii)}}\null }} and \lk{section*.554}{\textup{{\textup  {(i)}}\null }}$\Rightarrow$\lk{section*.556}{\textup{{\textup  {(iii)}}\null }}.
Since $Y\in\Cpd_n^{\mathrm{paste}}$ is $0$-truncated in $\Cpd_n$ and every $\Gen_k(Y)$ is discrete, \cite[{Corollary~4.7.2.12, \href{https://kerodon.net/tag/05FN}{Tag\nobreakspace 05FN}}]{Lur18} shows that $X$ is $0$-truncated in $\Cpd_n$ if and only if $f$ is $0$-truncated in $\Cpd_n$, and that $X$ is discrete if and only if $\Gen_k(f)$ is $0$-truncated in $\Spa$ for every $0\leq k\leq n$.
Hence \lk{lemma.6.1.16}{Lemma\nobreakspace 6.1.16\null } at $m=0$ yields \lk{section*.555}{\textup{{\textup  {(ii)}}\null }}$\Leftrightarrow$\lk{section*.556}{\textup{{\textup  {(iii)}}\null }}.

To prove \lk{section*.555}{\textup{{\textup  {(ii)}}\null }}$\Rightarrow$\lk{section*.554}{\textup{{\textup  {(i)}}\null }}, assume that $X$ is $0$-truncated in $\Cpd_n$.
Fix $0\leq k\leq n$ and $P\in\Mol_k$ with $X(P)\neq\varnothing$.
Under the fully faithful inclusion $\Cpd_k\hookrightarrow\Cpd_n$ (\lk{notation.2.1.4}{Notation\nobreakspace 2.1.4\null }, \lk{lemma.2.1.7}{Lemma\nobreakspace 2.1.7\null }), we have $X(P)\simeq\Map_{\Cpd_n}(\Gen P,X)$ and $Y(P)\simeq\Map_{\Cpd_n}(\Gen P,Y)$ (\lk{notation.3.1.13}{Notation\nobreakspace 3.1.13\null }).
Both spaces are discrete because $X$ and $Y$ are $0$-truncated in $\Cpd_n$.
Postcomposition with $f\colon X\to Y$ defines an $\Aut_{\Mol_k}(P)$-equivariant function $f_*\colon X(P)\to Y(P)$ of discrete sets; in particular, $Y(P)\neq\varnothing$.
By \lk{section*.548}{Theorem\nobreakspace 6.1.12\null \nobreakspace\textup{{\textup  {(i)}}\null }\nobreakspace\textup{{\textup  {(c)}}\null }} applied to $Y\in\Cpd_n^{\mathrm{paste}}$, $\Aut_{\Mol_k}(P)$ is discrete and $\pi_0\Aut_{\Mol_k}(P)$ acts freely on $Y(P)$.
Let $\phi\in\pi_0\Aut_{\Mol_k}(P)$ and $g\in X(P)$ satisfy $g\circ\Gen(\phi)=g$ in $X(P)$.
Then $(f_*g)\circ\Gen(\phi)=f_*(g\circ\Gen(\phi))=f_*g$ in $Y(P)$, so $\phi=\id$ by freeness on $Y(P)$.
Thus $\Aut_{\Mol_k}(P)$ is discrete and acts freely on $X(P)$.
Since $0\leq k\leq n$ and $P\in\Mol_k$ with $X(P)\neq\varnothing$ were arbitrary, $X\in\Cpd_n^{\mathrm{paste}}$ by \lk{section*.548}{Theorem\nobreakspace 6.1.12\null \nobreakspace\textup{{\textup  {(i)}}\null }\nobreakspace\textup{{\textup  {(c)}}\null }}$\Rightarrow$\lk{section*.546}{\textup{{\textup  {(i)}}\null }\nobreakspace \textup{{\textup  {(a)}}\null }}.
\end{proof}

\begin{definition}[Subcomputads]
\label{def:pcpd-subcomputads}
Let $n\geq0$ and let $X\in\Cpd_n$.
A \emph{subcomputad} of $X$, written $X'\subseteq X$, is a $(-1)$-truncated morphism $X'\to X$ in $\Cpd_n$.
\end{definition}

\begin{construction}[Truncation of a computad]
\label{con:pcpd-truncation-image}
Let $n\geq0$ and let $Z\in\Cpd_n$.
Under the equivalence $\Cpd_n\simeq\PSh(\Atom_n)$ (\lk{theorem.3.3.12}{Theorem\nobreakspace 3.3.12\null }), write $\eta\colon Z\to\tau_{\leq0}^{\Cpd_n}Z$ for the unit of the pointwise $0$-truncation, given by postcomposition with $\tau_{\leq0}\colon\Spa\to\tau_{\leq0}\Spa$ (\cite[{Example~9.5.6.18, \href{https://kerodon.net/tag/06VC}{Tag\nobreakspace 06VC}}]{Lur18}).
\end{construction}

\needspace{10\baselineskip}
\begin{proposition}[Truncations over pasting computads are pasting]
\label{prop:pcpd-pasting-reflection}
Let $n\geq0$, let $X\in\Cpd_n^{\mathrm{paste}}$, and let $g\colon Z\to X$ be a morphism in $\Cpd_n$.
Use the truncation $\eta\colon Z\to\tau_{\leq0}^{\Cpd_n}Z$ of \lk{construction.6.1.19}{Construction\nobreakspace 6.1.19\null }.
\begin{enumerate}[label=\textup{(\roman*)}]
  \item\ilb{item:pcpd-pasting-reflection-universal}
    The computad $\tau_{\leq0}^{\Cpd_n}Z$ lies in $\Cpd_n^{\mathrm{paste}}$, and $\eta\colon Z\to\tau_{\leq0}^{\Cpd_n}Z$ is universal among morphisms from $Z$ into pasting $n$-computads.
  \item\ilb{item:pcpd-pasting-reflection-generators}
    For every $0\leq k\leq n$, the map induced by $\eta$ is an equivalence of discrete sets
    \[
      \pi_0\Gen_k(Z)\xrightarrow{\ \simeq\ }\Gen_k\bigl(\tau_{\leq0}^{\Cpd_n}Z\bigr),
    \]
    natural in $Z\in(\Cpd_n)_{/X}$.
    If $Z=\Gen(P)$ for an $n$-molecule $P\in\Mol_n$, then for every $0\leq k\leq n$ the discrete set $\Gen_k(\tau_{\leq0}^{\Cpd_n}Z)$ is finite.
\end{enumerate}
\end{proposition}
\begin{proof}[prf:pcpd-pasting-reflection]
\emph{Assertion~\lk{section*.558}{\textup{{\textup  {(i)}}\null }}.}
Under $\Cpd_n\simeq\PSh(\Atom_n)$ (\lk{theorem.3.3.12}{Theorem\nobreakspace 3.3.12\null }), the Yoneda lemma and closure of $0$-truncated spaces under limits (\cite[{Proposition~8.4.2.5, \href{https://kerodon.net/tag/03W6}{Tag\nobreakspace 03W6}}]{Lur18}, \cite[{Theorem~8.4.2.1, \href{https://kerodon.net/tag/03W2}{Tag\nobreakspace 03W2}}]{Lur18}, \cite[{Definition~8.4.1.15, \href{https://kerodon.net/tag/03VP}{Tag\nobreakspace 03VP}}]{Lur18}, \cite[{Corollary~7.3.8.7, \href{https://kerodon.net/tag/06TJ}{Tag\nobreakspace 06TJ}}]{Lur18}) show that a presheaf $Y\in\PSh(\Atom_n)$ is $0$-truncated if and only if $Y(A)$ is discrete for every $A\in\Atom_n$.
Hence $\eta\colon Z\to\tau_{\leq0}^{\Cpd_n}Z$ is the $0$-truncation reflection in $\Cpd_n$.
Because $X\in\Cpd_n^{\mathrm{paste}}$ is $0$-truncated in $\Cpd_n$ (\lk{lemma.6.1.6}{Lemma\nobreakspace 6.1.6\null }, \lk{lemma.6.1.7}{Lemma\nobreakspace 6.1.7\null }), $g$ factors through $\eta\colon Z\to\tau_{\leq0}^{\Cpd_n}Z$.
Therefore $\tau_{\leq0}^{\Cpd_n}Z\in\Cpd_n^{\mathrm{paste}}$ by \lk{proposition.6.1.17}{Proposition\nobreakspace 6.1.17\null }.
Since every $Y\in\Cpd_n^{\mathrm{paste}}$ is $0$-truncated in $\Cpd_n$, precomposition with $\eta$ induces an equivalence $\Map_{\Cpd_n}(\tau_{\leq0}^{\Cpd_n}Z,Y)\xrightarrow{\simeq}\Map_{\Cpd_n}(Z,Y)$, so $\eta$ is universal among morphisms from $Z$ into $\Cpd_n^{\mathrm{paste}}$.

\emph{Assertion~\lk{section*.559}{\textup{{\textup  {(ii)}}\null }}.}
Fix $0\leq k\leq n$.
Both $\Gen_k(\tau_{\leq0}^{\Cpd_n}Z)$ and $\Gen_k(X)$ are discrete (\lk{lemma.6.1.6}{Lemma\nobreakspace 6.1.6\null }), and the factorization $Z\xrightarrow{\eta}\tau_{\leq0}^{\Cpd_n}Z\to X$ of $g$ induces maps
\[
  \Gen_k(Z)\xrightarrow{\ \Gen_k(\eta)\ }\Gen_k\bigl(\tau_{\leq0}^{\Cpd_n}Z\bigr)\longrightarrow\Gen_k(X).
\]
Because $\Gen_k(X)$ is discrete, every space over $\Gen_k(X)$ decomposes as the coproduct of its homotopy fibres over $e\in\Gen_k(X)$.
Fix $e\in\Gen_k(X)$.
If $k\geq1$, let $B\in(\partial\Mol_k)^{\simeq}$ be the boundary profile of $e$ (\lk{section*.288}{Lemma\nobreakspace 3.3.9\null \nobreakspace\textup{{\textup  {(i)}}\null }}), put $A:=\At(B)$, and let $x\in X(A)$ be the point corresponding to $e$ under \lk{section*.289}{Lemma\nobreakspace 3.3.9\null \nobreakspace\textup{{\textup  {(ii)}}\null }}; if $k=0$, set $A:=\At(\varnothing)$ and $x:=e\in X(A)\simeq\Gen_0(X)$.
In both cases, pullback pasting along \lk{section*.289}{Lemma\nobreakspace 3.3.9\null \nobreakspace\textup{{\textup  {(ii)}}\null }} identifies the homotopy fibres over $e\in\Gen_k(X)$ with those over $x\in X(A)$ in $Z(A)\to(\tau_{\leq0}^{\Cpd_n}Z)(A)\to X(A)$.
Since $X(A)$ is discrete and $(\tau_{\leq0}^{\Cpd_n}Z)(A)\simeq\pi_0Z(A)$, the fibre over $x\in X(A)$ is
\[
  \fib_x\bigl((\tau_{\leq0}^{\Cpd_n}Z)(A)\to X(A)\bigr)\simeq\pi_0\fib_x\bigl(Z(A)\to X(A)\bigr).
\]
Taking the coproduct over all $e\in\Gen_k(X)$ gives the equivalence $\pi_0\Gen_k(Z)\xrightarrow{\simeq}\Gen_k(\tau_{\leq0}^{\Cpd_n}Z)$.
Because it is induced by the natural unit map $\Gen_k(\eta)$ into the discrete target $\Gen_k(\tau_{\leq0}^{\Cpd_n}Z)$, it is natural in $Z\in(\Cpd_n)_{/X}$.
Finally, if $Z=\Gen(P)$ for $P\in\Mol_n$, then $\pi_0\Gen_k(P)$ is finite (\lk{section*.321}{Theorem\nobreakspace 3.4.7\null \nobreakspace\textup{{\textup  {(i)}}\null }}), so $\Gen_k(\tau_{\leq0}^{\Cpd_n}Z)$ is finite.
\end{proof}

\begin{corollary}[Subcomputads of pasting computads are pasting]
\label{cor:pcpd-subcomputads-pasting}
Let $n\geq0$ and let $X\in\Cpd_n^{\mathrm{paste}}$.
Every subcomputad $X'\subseteq X$ (\lk{definition.6.1.18}{Definition\nobreakspace 6.1.18\null }) belongs to $\Cpd_n^{\mathrm{paste}}$.
\end{corollary}
\begin{proof}[prf:pcpd-subcomputads-pasting]
Let $X'\to X$ be a subcomputad.
For every $0\leq k\leq n$, the map $\Gen_k(X')\to\Gen_k(X)$ is $(-1)$-truncated (\lk{lemma.6.1.16}{Lemma\nobreakspace 6.1.16\null }) with discrete target $\Gen_k(X)$ (\lk{lemma.6.1.6}{Lemma\nobreakspace 6.1.6\null }), so $\Gen_k(X')$ is discrete \cite[{Corollary~4.7.2.12, \href{https://kerodon.net/tag/05FN}{Tag\nobreakspace 05FN}}]{Lur18}.
Hence $X'\in\Cpd_n^{\mathrm{paste}}$ by \lk{proposition.6.1.17}{Proposition\nobreakspace 6.1.17\null }.
\end{proof}

\begin{proposition}[Automorphisms of labellable molecules permute generators faithfully]
\label{prop:pcpd-pasting-subcomputads}
Let $n\geq0$, let $X\in\Cpd_n^{\mathrm{paste}}$, let $0\leq k\leq n$, and let $P\in\Mol_k$ satisfy $X(P)\neq\varnothing$.
Then $\Aut_{\Mol_k}(P)$ is discrete, the homomorphism
\[
  \pi_0\Aut_{\Mol_k}(P)\longrightarrow\prod_{j=0}^k\Sym\bigl(\pi_0\Gen_j(P)\bigr)
\]
sending $\phi\mapsto(\pi_0\Gen_j(\phi))_{0\leq j\leq k}$ is injective, and the group $\pi_0\Aut_{\Mol_k}(P)$ is finite.
\end{proposition}
\begin{proof}[prf:pcpd-pasting-subcomputads]
Choose $g\in X(P)$.
By \lk{lemma.6.1.6}{Lemma\nobreakspace 6.1.6\null }, we have $X_{\leq k}\in\Cpd_k^{\mathrm{paste}}$.
Applying \lk{lemma.6.1.7}{Lemma\nobreakspace 6.1.7\null } to $Z=\Gen P$ and $Y=X_{\leq k}$ (\lk{notation.3.1.13}{Notation\nobreakspace 3.1.13\null }, \lk{notation.2.1.4}{Notation\nobreakspace 2.1.4\null }) shows that $X(P)=\Map_{\Cpd_k}(\Gen P,X_{\leq k})$ is discrete and injects into $\prod_{j=0}^k\Hom_{\Set}(\pi_0\Gen_j(P),\pi_0\Gen_j(X))$ via $h\mapsto(\pi_0\Gen_j(h))_{0\leq j\leq k}$.

By \lk{section*.548}{Theorem\nobreakspace 6.1.12\null \nobreakspace\textup{{\textup  {(i)}}\null }\nobreakspace\textup{{\textup  {(c)}}\null }} applied to $X$, $\Aut_{\Mol_k}(P)$ is discrete and $\pi_0\Aut_{\Mol_k}(P)$ acts freely on $X(P)$ by precomposition.
For every $\phi\in\pi_0\Aut_{\Mol_k}(P)$, the induced equivalence $\Gen(\phi)\colon\Gen P\xrightarrow{\simeq}\Gen P$ (\lk{theorem.2.6.2}{Theorem\nobreakspace 2.6.2\null }, \lk{notation.2.6.4}{Notation\nobreakspace 2.6.4\null }) gives, for every $0\leq j\leq k$, an equivalence $\Gen_j(\phi)$ in $\Spa$, so $\pi_0\Gen_j(\phi)\in\Sym(\pi_0\Gen_j(P))$.
Suppose $\phi\in\pi_0\Aut_{\Mol_k}(P)$ satisfies $\pi_0\Gen_j(\phi)=\id_{\pi_0\Gen_j(P)}$ for every $0\leq j\leq k$.
Then for every $0\leq j\leq k$,
\[
  \pi_0\Gen_j\bigl(g\circ\Gen(\phi)\bigr)=\pi_0\Gen_j(g)\circ\pi_0\Gen_j(\phi)=\pi_0\Gen_j(g).
\]
By the injection of $X(P)$ established above, $g\circ\Gen(\phi)=g$ in $X(P)$.
Freeness of the action gives $\phi=\id$, so $\pi_0\Aut_{\Mol_k}(P)\to\prod_{j=0}^k\Sym(\pi_0\Gen_j(P))$ is injective.
For every $0\leq j\leq k$, the set $\pi_0\Gen_j(P)$ is finite (\lk{section*.321}{Theorem\nobreakspace 3.4.7\null \nobreakspace\textup{{\textup  {(i)}}\null }}).
Hence the product $\prod_{j=0}^k\Sym(\pi_0\Gen_j(P))$ is finite, and therefore $\pi_0\Aut_{\Mol_k}(P)$ is finite.
\end{proof}

\begin{proposition}[Absence of higher scalars]
\label{prop:pcpd-no-higher-scalars}
Let $n\geq0$, let $X\in\Cpd_n^{\mathrm{paste}}$, and let $2\leq m\leq n$.
Using the iterated identity notation of \lk{definition.1.1.22}{Definition\nobreakspace 1.1.22\null }, for every $(m-2)$-cell $v\colon c_{m-2}\to\Free X$ and every $m$-cell $x\colon c_m\to\Free X$ with $x\sigma_{m-1}^-=x\sigma_{m-1}^+=1_v$, we have $x=1^2_v$.
\end{proposition}
\begin{proof}[prf:pcpd-no-higher-scalars]
Suppose for contradiction that there exist an $(m-2)$-cell $v\colon c_{m-2}\to\Free X$ and an $m$-cell $x\colon c_m\to\Free X$ with $x\sigma_{m-1}^-=x\sigma_{m-1}^+=1_v$ and $x\neq 1^2_v$.
Replacing $X$ by $X_{\leq m}$ (\lk{lemma.6.1.6}{Lemma\nobreakspace 6.1.6\null }, \lk{corollary.2.4.1}{Corollary\nobreakspace 2.4.1\null }, \lk{section*.72}{Lemma\nobreakspace 1.1.29\null \nobreakspace\textup{{\textup  {(iii)}}\null }}), we may assume $m=n$.

\emph{Step~1: doubling the top generators produces a pasting computad $Y$ with a swap $\mathrm{sw}$.}
View $X_{\leq m-1}$ in $\Cpd_m$ via \lk{notation.2.1.4}{Notation\nobreakspace 2.1.4\null } with the truncation counit $X_{\leq m-1}\to X$ (\lk{lemma.2.1.7}{Lemma\nobreakspace 2.1.7\null }), and form the pushout
\[
  Y:=X\mathop{\amalg}_{X_{\leq m-1}}X\in\Cpd_m,
\]
with pushout legs $\iota_1,\iota_2\colon X\to Y$.
By \lk{lemma.2.1.7}{Lemma\nobreakspace 2.1.7\null } and \lk{definition.2.1.2}{Definition\nobreakspace 2.1.2\null }, we have $Y_{\leq m-1}\simeq X_{\leq m-1}$ and $\Gen_m(Y)\simeq\Gen_m(X)\amalg\Gen_m(X)$ with attaching map $(\partial_m,\partial_m)$.
The universal property of the pushout yields the fold morphism $\nabla:=(\id_X,\id_X)\colon Y\to X$ and the swap automorphism $\mathrm{sw}:=(\iota_2,\iota_1)\colon Y\xrightarrow{\simeq}Y$ satisfying $\nabla\circ\iota_1\simeq\id_X\simeq\nabla\circ\iota_2$, $\mathrm{sw}\circ\iota_1\simeq\iota_2$, and $\mathrm{sw}\circ\iota_2\simeq\iota_1$.
For every $0\leq k<m$, each of $\iota_1,\iota_2,\nabla,\mathrm{sw}$ induces $\id_{\Gen_k(X)}$ on $\Gen_k$.
On $\Gen_m(Y)\simeq\Gen_m(X)\amalg\Gen_m(X)$, $\iota_1$ and $\iota_2$ induce the two summand inclusions, $\nabla$ induces the fold, and $\mathrm{sw}$ swaps the two summands without fixed points.
Because $X\in\Cpd_m^{\mathrm{paste}}$ is discrete (\lk{lemma.6.1.6}{Lemma\nobreakspace 6.1.6\null }), $Y$ is discrete.
Applying \lk{section*.556}{Proposition\nobreakspace 6.1.17\null \nobreakspace\textup{{\textup  {(iii)}}\null }}$\Rightarrow$\lk{section*.554}{\textup{{\textup  {(i)}}\null }} to $\nabla\colon Y\to X$ yields $Y\in\Cpd_m^{\mathrm{paste}}$.
Because $\pi_0\Gen_k(\nabla\circ\mathrm{sw})=\pi_0\Gen_k(\nabla)$ for every $0\leq k\leq m$, the injection of \lk{lemma.6.1.7}{Lemma\nobreakspace 6.1.7\null } gives $\nabla\circ\mathrm{sw}\simeq\nabla$ in $\Map_{\Cpd_m}(Y,X)$.

\emph{Step~2: strict Eckmann--Hilton interchange produces a $\Free(\mathrm{sw})$-invariant cell $z$ with $\deg_m^{\mathrm{str}}(z)>0$.}
By \lk{section*.549}{Theorem\nobreakspace 6.1.12\null \nobreakspace\textup{{\textup  {(ii)}}\null }} and \lk{theorem.A.3.10}{Theorem\nobreakspace A.3.10\null }, we have natural equivalences $\Free X\simeq\Free_{\Pol_m}(X^{\mathrm{str}})$ and $\Free Y\simeq\Free_{\Pol_m}(Y^{\mathrm{str}})$ with strict $m$-categories, under which $\Free\iota_1,\Free\iota_2,\Free\nabla,\Free(\mathrm{sw})$ are strict $m$-functors.
Write $s_j(u):=u\sigma_j^-$ and $t_j(u):=u\sigma_j^+$ for $j$-sources and $j$-targets.
If $x=1_u$ for an $(m-1)$-cell $u$, then $u=s_{m-1}(1_u)=s_{m-1}(x)=1_v$ and hence $x=1^2_v$, contradicting $x\neq 1^2_v$.
Thus $x$ is not an identity $m$-cell, so $\deg_m^{\mathrm{str}}(x)>0$ (\lk{section*.532}{Lemma\nobreakspace 6.1.3\null \nobreakspace\textup{{\textup  {(iii)}}\null }}).
Since $(\iota_1)_{\leq m-1}\simeq(\iota_2)_{\leq m-1}\simeq\id_{X_{\leq m-1}}$, \lk{section*.530}{Lemma\nobreakspace 6.1.3\null \nobreakspace\textup{{\textup  {(i)}}\null }} shows that $\Free\iota_1$ and $\Free\iota_2$ agree on all cells of dimension at most $m-1$.
Set $w:=(\Free\iota_1)(v)=(\Free\iota_2)(v)$, $x_1:=(\Free\iota_1)(x)$, and $x_2:=(\Free\iota_2)(x)$.
In the strict $m$-category $\Free_{\Pol_m}(Y^{\mathrm{str}})$ ($m\geq2$), we have the boundary equalities
\[
  s_{m-1}(x_1)=t_{m-1}(x_1)=1_w=s_{m-1}(x_2)=t_{m-1}(x_2),
\]
and the globular identities give, for each $i\in\{1,2\}$, $s_{m-2}(x_i)=s_{m-2}(1_w)=w=t_{m-2}(1_w)=t_{m-2}(x_i)$.
Because $1^2_w=1_{1_w}$ is a two-sided unit both for $\circ_{m-1}$ on $m$-cells with $(m-1)$-faces $1_w$ and for $\circ_{m-2}$ on $m$-cells with $(m-2)$-faces $w$, strict middle-four interchange between $\circ_{m-1}$ and $\circ_{m-2}$ yields the equalities
\begin{equations*}[rCl]
  x_2\circ_{m-1}x_1
  &=&(x_2\circ_{m-2}1^2_w)\circ_{m-1}(1^2_w\circ_{m-2}x_1)\\
  &=&(x_2\circ_{m-1}1^2_w)\circ_{m-2}(1^2_w\circ_{m-1}x_1)\\
  &=&x_2\circ_{m-2}x_1\\
  &=&(1^2_w\circ_{m-1}x_2)\circ_{m-2}(x_1\circ_{m-1}1^2_w)\\
  &=&(1^2_w\circ_{m-2}x_1)\circ_{m-1}(x_2\circ_{m-2}1^2_w)\\
  &=&x_1\circ_{m-1}x_2.
\end{equations*}
Set $z:=x_2\circ_{m-1}x_1$.
Since $\Free(\mathrm{sw})$ is a strict $m$-functor exchanging $x_1$ and $x_2$, we obtain the equalities
\[
  (\Free\mathrm{sw})(z)=(\Free\mathrm{sw})(x_2)\circ_{m-1}(\Free\mathrm{sw})(x_1)=x_1\circ_{m-1}x_2=z.
\]
For each $i\in\{1,2\}$, uniqueness in \lk{section*.532}{Lemma\nobreakspace 6.1.3\null \nobreakspace\textup{{\textup  {(iii)}}\null }} gives $\deg_m^{\mathrm{str}}\circ\Free\iota_i=\deg_m^{\mathrm{str}}$ on $\Free X$, so additivity yields $\deg_m^{\mathrm{str}}(z)=\deg_m^{\mathrm{str}}(x_2)+\deg_m^{\mathrm{str}}(x_1)=2\deg_m^{\mathrm{str}}(x)>0$.

\emph{Step~3: the support $Q$ of $z$ admits a nontrivial automorphism fixing its induced $X$-labelling.}
Take the active--inert support factorization (\lk{definition.1.3.1}{Definition\nobreakspace 1.3.1\null }, \lk{theorem.2.6.7}{Theorem\nobreakspace 2.6.7\null }, \lk{definition.3.1.1}{Definition\nobreakspace 3.1.1\null }, \lk{theorem.2.6.2}{Theorem\nobreakspace 2.6.2\null })
\[
  c_m\xactto[q]Q\xinertto[\Free g]\Free Y,
\]
with $(Q,q)\in\Mol_m$ and $g\in Y(Q)=\Map_{\Cpd_m}(\Gen Q,Y)$.
Because $\Free(\mathrm{sw})$ is an equivalence and hence inert (\lk{section*.84}{Proposition\nobreakspace 1.2.15\null \nobreakspace\textup{{\textup  {(ii)}}\null }}), the two composites
\[
  c_m\xactto[q]Q\xinertto[\Free g]\Free Y,
  \qquad
  c_m\xactto[q]Q\xinertto[\Free(\mathrm{sw}\circ g)]\Free Y
\]
are both active--inert factorizations of $z=(\Free\mathrm{sw})(z)$ in the gaunt category $\Free Y$.
Uniqueness of active--inert factorizations (\lk{section*.88}{Proposition\nobreakspace 1.2.15\null \nobreakspace\textup{{\textup  {(vi)}}\null }}) yields $\phi\in\Aut_{\Mol_m}(Q)$ with $\Free g\circ\phi\simeq\Free(\mathrm{sw}\circ g)$.
By \lk{theorem.2.6.2}{Theorem\nobreakspace 2.6.2\null }, we obtain $g\circ\Gen(\phi)\simeq\mathrm{sw}\circ g$ in $Y(Q)$.

By \lk{lemma.6.1.13}{Lemma\nobreakspace 6.1.13\null }, \lk{section*.186}{Lemma\nobreakspace 2.4.16\null \nobreakspace\textup{{\textup  {(iii)}}\null }}, and \lk{lemma.3.4.3}{Lemma\nobreakspace 3.4.3\null },
\[
  \#\Gen_m(Q)=\deg_m(q)=\deg_m\bigl((\Free g)(q)\bigr)=\deg_m(z)=\deg_m^{\mathrm{str}}(z)=2\deg_m^{\mathrm{str}}(x)>0.
\]
Since $\Gen_m(Q)$ is finite discrete (\lk{section*.321}{Theorem\nobreakspace 3.4.7\null \nobreakspace\textup{{\textup  {(i)}}\null }}), there exists $e\in\Gen_m(Q)$.
Because $\Gen_m(\mathrm{sw})$ acts without fixed points on $\Gen_m(Y)\simeq\Gen_m(X)\amalg\Gen_m(X)$, applying $\pi_0\Gen_m$ to $g\circ\Gen(\phi)\simeq\mathrm{sw}\circ g$ gives the relation
\[
  \pi_0\Gen_m(g)\bigl(\pi_0\Gen_m(\phi)(e)\bigr)=\pi_0\Gen_m(\mathrm{sw})\bigl(\pi_0\Gen_m(g)(e)\bigr)\neq\pi_0\Gen_m(g)(e).
\]
Hence $\pi_0\Gen_m(\phi)(e)\neq e$, so $\phi\neq\id$ in $\pi_0\Aut_{\Mol_m}(Q)$.
On the other hand, postcomposing $g\circ\Gen(\phi)\simeq\mathrm{sw}\circ g$ with $\nabla\colon Y\to X$ and using $\nabla\circ\mathrm{sw}\simeq\nabla$ yields the equivalences
\[
  (\nabla\circ g)\circ\Gen(\phi)\simeq\nabla\circ(\mathrm{sw}\circ g)\simeq\nabla\circ g
\]
in $X(Q)$.
This contradicts freeness of the $\Aut_{\Mol_m}(Q)$-action on $X(Q)$ (\lk{section*.548}{Theorem\nobreakspace 6.1.12\null \nobreakspace\textup{{\textup  {(i)}}\null }\nobreakspace\textup{{\textup  {(c)}}\null }}) and proves the claim.
\end{proof}

\begin{remark}[Endomorphisms in dimension one]
\label{rem:pcpd-scalar-dim-one}
The analogue of \lk{proposition.6.1.23}{Proposition\nobreakspace 6.1.23\null } with a vertex in place of the common identity face fails in dimension one.
The discrete $1$-computad $L\in\Cpd_1$ with $\Gen_0(L)=\{\ast\}$ and $\Gen_1(L)=\{e\colon\ast\to\ast\}$ is pasting by \lk{corollary.6.1.14}{Corollary\nobreakspace 6.1.14\null }, and the endomorphism $e$ in $\Free L\simeq\Bdeloop{1}\N$ is not an identity.
\end{remark}

\begin{proposition}[Pasting computads are closed under nonempty limits]
\label{prop:pcpd-pasting-limits}
Let $n\geq0$.
The full subcategory $\Cpd_n^{\mathrm{paste}}\hookrightarrow\Cpd_n$ is closed under all nonempty small limits in $\Cpd_n$.
\end{proposition}
\begin{proof}[prf:pcpd-pasting-limits]
Let $I$ be a nonempty small $\infty$-category, let $F\colon I\to\Cpd_n^{\mathrm{paste}}$ be a diagram, and put $X:=\lim_IF$ in $\Cpd_n$.
For every $i\in I$, $F(i)$ is $0$-truncated in $\Cpd_n$ (\lk{lemma.6.1.6}{Lemma\nobreakspace 6.1.6\null }, \lk{lemma.6.1.7}{Lemma\nobreakspace 6.1.7\null }), so $X$ is $0$-truncated \cite[{Corollary~7.3.8.7, \href{https://kerodon.net/tag/06TJ}{Tag\nobreakspace 06TJ}}]{Lur18}.
Choosing $i_0\in I$ gives a projection $X\to F(i_0)$ into a pasting computad, so $X\in\Cpd_n^{\mathrm{paste}}$ by \lk{proposition.6.1.17}{Proposition\nobreakspace 6.1.17\null }.
\end{proof}

\begin{proposition}[The terminal computad is pasting only for $n\leq1$]
\label{prop:pcpd-terminal-computad}
Let $n\geq0$, and let $U_n(\{\bullet\})\in\Cpd_n$ be the terminal $n$-computad (\lk{lemma.2.7.3}{Lemma\nobreakspace 2.7.3\null }).
\begin{enumerate}[label=\textup{(\roman*)}]
  \item\ilb{item:pcpd-terminal-computad-truncated}
    $U_n(\{\bullet\})$ is $0$-truncated in $\Cpd_n$.
  \item\ilb{item:pcpd-terminal-computad-pasting}
    $U_n(\{\bullet\})\in\Cpd_n^{\mathrm{paste}}$ if and only if $n\leq1$.
  \item\ilb{item:pcpd-terminal-computad-discrete}
    $U_n(\{\bullet\})$ is discrete (\lk{definition.2.6.5}{Definition\nobreakspace 2.6.5\null }) if and only if $n\leq2$.
\end{enumerate}
\end{proposition}
\begin{proof}[prf:pcpd-terminal-computad]
\emph{Assertion~\lk{section*.565}{\textup{{\textup  {(i)}}\null }}.}
Every terminal object is $0$-truncated (\cite[{Definition~4.7.1.1, \href{https://kerodon.net/tag/05EC}{Tag\nobreakspace 05EC}}]{Lur18}, \cite[{Remark~4.7.3.2, \href{https://kerodon.net/tag/06QZ}{Tag\nobreakspace 06QZ}}]{Lur18}).

\emph{Assertion~\lk{section*.566}{\textup{{\textup  {(ii)}}\null }}.}
For $n=0$, $U_0(\{\bullet\})\simeq\ast$ is discrete and pasting.
For $n=1$, \lk{lemma.2.7.3}{Lemma\nobreakspace 2.7.3\null } gives $\Gen_0(U_1(\{\bullet\}))\simeq\ast$ and $\Gen_1(U_1(\{\bullet\}))\simeq\Map(\partial c_1,\ast)\simeq\ast$, so $U_1(\{\bullet\})$ is discrete and hence pasting by \lk{corollary.6.1.14}{Corollary\nobreakspace 6.1.14\null }.
For $n\geq2$, suppose that $U_n(\{\bullet\})$ is pasting; then so is $U_2(\{\bullet\})\simeq U_n(\{\bullet\})_{\leq2}$ (\lk{lemma.6.1.6}{Lemma\nobreakspace 6.1.6\null }).
Write $\Univ{1}=\Free U_1(\{\bullet\})$ (\lk{definition.2.7.4}{Definition\nobreakspace 2.7.4\null }).
Let $v$ be the $0$-cell of $\Univ{1}$ given by the generator in $\Gen_0(U_1(\{\bullet\}))\simeq\ast$, and let $e\in\Gen_2(U_2(\{\bullet\}))\simeq\Map(\partial c_2,\Univ{1})$ (\lk{lemma.2.7.3}{Lemma\nobreakspace 2.7.3\null }) be the constant sphere $\partial c_2\to c_0\xrightarrow{v}\Univ{1}$.
Its cell $x=\gamma(e)$ (\lk{definition.2.1.8}{Definition\nobreakspace 2.1.8\null }) restricts to $e$ on $\partial c_2$, so $x\sigma_1^-=x\sigma_1^+=1_v$, and \lk{proposition.6.1.23}{Proposition\nobreakspace 6.1.23\null } gives $x=1^2_v\in\im(\walkingid^*)$.
This contradicts primitivity of the generator cell $x$ (\lk{proposition.2.5.3}{Proposition\nobreakspace 2.5.3\null }, \lk{definition.2.5.2}{Definition\nobreakspace 2.5.2\null }), so $U_n(\{\bullet\})\notin\Cpd_n^{\mathrm{paste}}$.

\emph{Assertion~\lk{section*.567}{\textup{{\textup  {(iii)}}\null }}.}
For $n\leq1$, $U_n(\{\bullet\})$ is discrete by \lk{section*.566}{\textup{{\textup  {(ii)}}\null }} and \lk{lemma.6.1.6}{Lemma\nobreakspace 6.1.6\null }.
For $n=2$, by \lk{lemma.2.7.3}{Lemma\nobreakspace 2.7.3\null }, $\partial c_2\simeq c_1\amalg_{\partial c_1}c_1$ (\lk{section*.57}{Lemma\nobreakspace 1.1.27\null \nobreakspace\textup{{\textup  {(i)}}\null }}), $\Map(\partial c_1,\Univ{1})\simeq\ast$, and $\Map(c_1,\Univ{1})\simeq\Mol_1^{\simeq}\simeq\N$ (\lk{proposition.3.1.16}{Proposition\nobreakspace 3.1.16\null }, \lk{corollary.3.3.21}{Corollary\nobreakspace 3.3.21\null }), we obtain
\begin{equations*}[rL]
  \Gen_2\bigl(U_2(\{\bullet\})\bigr)
  &\simeq\Map\bigl(\partial c_2,\Univ{1}\bigr)\\
  &\simeq\Map\bigl(c_1,\Univ{1}\bigr)\times\Map\bigl(c_1,\Univ{1}\bigr)
  \simeq\N\times\N,
\end{equations*}
so $U_2(\{\bullet\})$ is discrete.

Finally, for $n\geq3$, write $\Univ{2}=\Free U_2(\{\bullet\})$.
Since $U_2(\{\bullet\})\notin\Cpd_2^{\mathrm{paste}}$ while $U_1(\{\bullet\})\in\Cpd_1^{\mathrm{paste}}$ by \lk{section*.566}{\textup{{\textup  {(ii)}}\null }}, \lk{corollary.6.1.5}{Corollary\nobreakspace 6.1.5\null } shows that $\Map(c_2,\Univ{2})$ is not discrete.
Because $\Map(\partial c_2,\Univ{2})\simeq\Map(\partial c_2,\Univ{1})\simeq\N\times\N$ (\lk{corollary.2.4.1}{Corollary\nobreakspace 2.4.1\null }) is discrete, the boundary map
\[
  \Map\bigl(c_2,\Univ{2}\bigr)\longrightarrow\Map\bigl(\partial c_2,\Univ{2}\bigr)
\]
has a non-discrete fibre $F_{a,b}$ over some $(a,b)\in\N\times\N$.
By \lk{lemma.2.7.3}{Lemma\nobreakspace 2.7.3\null } and $\partial c_3\simeq c_2\amalg_{\partial c_2}c_2$ (\lk{section*.57}{Lemma\nobreakspace 1.1.27\null \nobreakspace\textup{{\textup  {(i)}}\null }}),
\[
  \Gen_3\bigl(U_n(\{\bullet\})\bigr)
  \simeq\Map\bigl(\partial c_3,\Univ{2}\bigr)
  \simeq\coprod_{(a,b)\in\N\times\N}(F_{a,b}\times F_{a,b})
\]
contains the non-discrete retract $F_{a,b}$ inside a union of components, so $U_n(\{\bullet\})$ is not discrete.
\end{proof}

\begin{remark}[Products versus discreteness]
\label{rem:pcpd-products-vs-discreteness}
For $1\leq a,b\leq n$, the product $c_a\times c_b$ in $\Catn{n}$ is not free (\lk{proposition.4.3.1}{Proposition\nobreakspace 4.3.1\null }), whereas the product in $\Cpd_n$ of two pasting computads is a pasting computad (\lk{proposition.6.1.25}{Proposition\nobreakspace 6.1.25\null }).

The map to a pasting computad in \lk{proposition.6.1.17}{Proposition\nobreakspace 6.1.17\null } is essential: for every $n\geq4$, \lk{example.21.1.18}{Example\nobreakspace 21.1.18\null } gives a finite discrete $n$-computad that is not $0$-truncated.
\end{remark}

\section{Finite CW type of cell spaces}\label{sec:pcpd-finite-cw}

Let $d\geq1$, and let $K$ be a finite discrete $d$-computad with pasting $(d-1)$-skeleton.
We show that the space of $d$-cells of $\Free K$ with fixed boundary and fixed generator degrees is a point or empty when all degrees vanish, and is otherwise a colimit of bead spaces over the opposite of a finite chain--cut poset (\lk{theorem.6.2.11}{Theorem\nobreakspace 6.2.11\null }).
From this decomposition we deduce that these cell spaces, together with their homotopy orbits under suitable actions of cyclic groups of prime order, have finite CW homotopy type (\lk{theorem.6.2.12}{Theorem\nobreakspace 6.2.12\null }).

\begin{definition}[The chain--cut poset]
\label{def:pcpd-chain-cut-poset}
Let $E$ be a finite set and let $\vec d\in\N^E\setminus\{0\}$.
Order the \emph{degree box}
\[
  \cB_{\vec d}:=\prod_{e\in E}\{0,1,\ldots,\vec d(e)\}\subseteq\N^E
\]
componentwise.
The \emph{chain--cut poset} $\cP_{\vec d}$ is the poset of pairs $(\mathbf v,C)$ consisting of a strictly increasing chain $\mathbf v=\{0=v_0<v_1<\cdots<v_N=\vec d\}\subseteq\cB_{\vec d}$ ($N\geq1$) and a subset $C\subseteq\mathbf v$ containing $\{0,\vec d\}$, ordered by the relation
\[
  (\mathbf v,C)\leq(\mathbf v',C')\quad\Longleftrightarrow\quad\mathbf v\subseteq\mathbf v'\text{ and }C'\subseteq C.
\]
A relation $(\mathbf v,C)\leq(\mathbf v\cup\{v\},C)$ in $\cP_{\vec d}$ with $v\notin\mathbf v$ is an \emph{elementary inner coface}, and a relation $(\mathbf v,C)\leq(\mathbf v,C\setminus\{w\})$ in $\cP_{\vec d}$ with $w\in C\setminus\{0,\vec d\}$ is an \emph{elementary bead merge}.
\end{definition}

\begin{lemma}[Chain--cut poset presentation of normalized graded necklaces]
\label{lem:pcpd-chain-cut-poset}
Let $E$ be a finite set, let $\vec d\in\N^E\setminus\{0\}$, let $\cJ_{\vec d}$ be the category of normalized graded necklaces of total degree $\vec d$ (\lk{section*.169}{Notation\nobreakspace 2.4.7\null \nobreakspace\textup{{\textup  {(2)}}\null }}), and let $\cP_{\vec d}$ be the chain--cut poset (\lk{definition.6.2.1}{Definition\nobreakspace 6.2.1\null }).
\begin{enumerate}[label=\textup{(\roman*)}]
  \item\ilb{item:pcpd-chain-cut-poset-isomorphism}
    Assigning to each $J=(T,\alpha)\in\cJ_{\vec d}$ its chain $\mathbf v(J)\subseteq\cB_{\vec d}$ of cumulative vertex degrees and its subset $C(J)\subseteq\mathbf v(J)$ consisting of $0$, $\vec d$, and the cumulative degrees of the wedge joints of $T$ defines an isomorphism of categories
    \[
      \cJ_{\vec d}\xrightarrow{\ \cong\ }\cP_{\vec d}.
    \]
    In particular, $\cJ_{\vec d}$ is a finite poset.
  \item\ilb{item:pcpd-chain-cut-poset-factorization}
    Every relation $(\mathbf v,C)\leq(\mathbf v',C')$ in $\cP_{\vec d}$ factors as $(\mathbf v,C)\leq(\mathbf v',C)\leq(\mathbf v',C')$ into a finite composite of elementary inner cofaces followed by a finite composite of elementary bead merges.
  \item\ilb{item:pcpd-chain-cut-poset-equivariance}
    For every discrete group $\Gamma$ acting on $E$ and fixing $\vec d$, the induced strict action of $\Gamma$ on $\cJ_{\vec d}$ corresponds under $\cJ_{\vec d}\xrightarrow{\cong}\cP_{\vec d}$ to the strict action $(g,(\mathbf v,C))\mapsto(g\cdot\mathbf v,g\cdot C)$ on $\cP_{\vec d}$.
\end{enumerate}
\end{lemma}
\begin{proof}[prf:pcpd-chain-cut-poset]
\emph{Assertion~\lk{section*.569}{\textup{{\textup  {(i)}}\null }}.}
Let $J=(T,\alpha)\in\cJ_{\vec d}$ have $T=\Delta^{m_1}\vee\cdots\vee\Delta^{m_b}$ ($b\geq1$, and for every $1\leq t\leq b$, $m_t\geq1$) and edge labels $\vec d_{t,i}\in\N^E\setminus\{0\}$ summing to $\vec d$.
Put $N:=\sum_{t=1}^b m_t\geq1$ and, for each $0\leq s\leq b$, $r_s:=\sum_{t=1}^s m_t$, so $r_0=0$ and $r_b=N$.
Index the vertices of $T$ consecutively as $0,1,\ldots,N$ by identifying the terminal vertex of bead $t$ with the initial vertex of bead $t+1$ at $r_t$, and for each $0\leq j\leq N$ let $v_j\in\N^E$ be the sum of the edge labels along the path from $0$ to $j$.
Because every edge label lies in $\N^E\setminus\{0\}$, the sequence $0=v_0<v_1<\cdots<v_N=\vec d$ is strictly increasing in $\cB_{\vec d}$.
Hence $j\mapsto v_j$ is injective, $\mathbf v(J):=\{v_0,\ldots,v_N\}$ is a strictly increasing chain in $\cB_{\vec d}$, and $C(J):=\{v_{r_0},\ldots,v_{r_b}\}$ satisfies $\{0,\vec d\}\subseteq C(J)\subseteq\mathbf v(J)$, so $(\mathbf v(J),C(J))\in\cP_{\vec d}$.
Conversely, let $(\mathbf v,C)\in\cP_{\vec d}$ with $\mathbf v=\{0=v_0<\cdots<v_N=\vec d\}$ and $C=\{v_{r_0}<\cdots<v_{r_b}\}$ ($0=r_0<r_1<\cdots<r_b=N$, $b\geq1$).
For each $1\leq t\leq b$, set $m_t:=r_t-r_{t-1}\geq1$, put $T:=\Delta^{m_1}\vee\cdots\vee\Delta^{m_b}$, and for every $1\leq t\leq b$ and every $1\leq i\leq m_t$ define the edge label
\[
  \vec d_{t,i}:=v_{r_{t-1}+i}-v_{r_{t-1}+i-1}\in\N^E\setminus\{0\}.
\]
These data recover the unique object $J\in\cJ_{\vec d}$ with $(\mathbf v(J),C(J))=(\mathbf v,C)$.

Now let $J=(T,\alpha)$ and $J'=(T',\alpha')$ belong to $\cJ_{\vec d}$, with cumulative vertex degrees $v_0,\ldots,v_N$ for $J$ and $v'_0,\ldots,v'_{N'}$ for $J'$, and put $(\mathbf v,C):=(\mathbf v(J),C(J))$ and $(\mathbf v',C'):=(\mathbf v(J'),C(J'))$.
Let $f\colon J\to J'$ be a morphism in $\cJ_{\vec d}$, that is, a necklace map $f\colon T\to T'$ preserving outer endpoints with $\alpha'\circ f=\alpha$.
We have $f(0)=0$, and for every $1\leq l\leq N$ the image of the edge $(l-1\to l)$ of $T$ has $\alpha'$-label $v'_{f(l)}-v'_{f(l-1)}=v_l-v_{l-1}$; hence for every $0\leq j\leq N$, summing over $1\leq l\leq j$ gives $v'_{f(j)}=v_j$.
Injectivity of $v'$ on the vertices of $T'$ uniquely determines $f$ on vertices, hence on all simplices of each bead, and yields $\mathbf v\subseteq\mathbf v'$.
Suppose for contradiction that there exists $c'\in C'\setminus C$.
Because $0,\vec d\in C\subseteq\mathbf v\subseteq\mathbf v'$ and $\mathbf v'$ is totally ordered, there exists $1\leq t\leq b$ with $v_{r_{t-1}}<c'<v_{r_t}$.
Since $f$ is a simplicial map, the $t$-th bead $\Delta^{m_t}$ of $T$ maps into a single bead of $T'$, whose vertices lie either all $\leq c'$ or all $\geq c'$ in $\mathbf v'$.
This contradicts the inequalities
\[
  v'_{f(r_{t-1})}=v_{r_{t-1}}<c'<v_{r_t}=v'_{f(r_t)}.
\]
Hence $C'\subseteq C$.

Conversely, suppose $\mathbf v\subseteq\mathbf v'$ and $C'\subseteq C$.
Assigning to each vertex $j$ of $T$ the unique vertex $f(j)$ of $T'$ with $v'_{f(j)}=v_j$ defines a strictly increasing map on vertices preserving initial and terminal vertices.
For every $1\leq t\leq b$, no element of $C'\subseteq C$ lies strictly between the consecutive elements $v_{r_{t-1}}<v_{r_t}$ of $C$, so the vertices $f(r_{t-1}),\ldots,f(r_t)$ lie in a single bead of $T'$.
Thus $f$ defines a simplicial necklace map $T\to T'$ satisfying, for every $1\leq j\leq N$, the edge-label identity
\[
  \alpha'\bigl(f(j-1)\to f(j)\bigr)
  =v'_{f(j)}-v'_{f(j-1)}
  =v_j-v_{j-1}
  =\alpha(j-1\to j).
\]
Hence $f$ is the unique morphism $J\to J'$ in $\cJ_{\vec d}$.
Therefore $J\mapsto(\mathbf v(J),C(J))$ is an isomorphism $\cJ_{\vec d}\xrightarrow{\cong}\cP_{\vec d}$.
Since $\#\cB_{\vec d}=\prod_{e\in E}(\vec d(e)+1)<\infty$, the poset $\cP_{\vec d}$ is finite, and hence $\cJ_{\vec d}$ is a finite poset.

\emph{Assertion~\lk{section*.570}{\textup{{\textup  {(ii)}}\null }}.}
Let $(\mathbf v,C)\leq(\mathbf v',C')$ in $\cP_{\vec d}$.
Then $\{0,\vec d\}\subseteq C'\subseteq C\subseteq\mathbf v\subseteq\mathbf v'$, so $(\mathbf v',C)\in\cP_{\vec d}$ and $(\mathbf v,C)\leq(\mathbf v',C)\leq(\mathbf v',C')$.
Inserting the elements of $\mathbf v'\setminus\mathbf v$ one at a time factors $(\mathbf v,C)\leq(\mathbf v',C)$ into elementary inner cofaces, and deleting the elements of $C\setminus C'$ one at a time factors $(\mathbf v',C)\leq(\mathbf v',C')$ into elementary bead merges.

\emph{Assertion~\lk{section*.571}{\textup{{\textup  {(iii)}}\null }}.}
Every $g\in\Gamma$ permutes $E$ fixing $\vec d$, so it induces an order-automorphism of $\cB_{\vec d}$ fixing $0$ and $\vec d$ and an automorphism of $G_{\N^E}$.
Postcomposing $\alpha\colon T\to G_{\N^E}$ with this automorphism sends $J=(T,\alpha)\in\cJ_{\vec d}$ to $g\cdot J\in\cJ_{\vec d}$ with $\mathbf v(g\cdot J)=g\cdot\mathbf v(J)$ and $C(g\cdot J)=g\cdot C(J)$.
Hence the induced strict action on $\cP_{\vec d}$ is $(g,(\mathbf v,C))\mapsto(g\cdot\mathbf v,g\cdot C)$.
\end{proof}

\begin{hypothesis}[Finite discrete cell data]
\label{hyp:pcpd-finite-discrete-cell-data}
Fix an integer $d\geq1$, a finite discrete $d$-computad $K\in\Cpd_d$ with $K_{\leq d-1}\in\Cpd_{d-1}^{\mathrm{paste}}$, a parallel pair of $(d-1)$-cells $(u_-,u_+)\in\Map(\partial c_d,\Free K_{\leq d-1})$, and a degree vector $\vec d\in\N^{E_d(K)}$, where $E_k(K):=\Gen_k(K)$ ($0\leq k\leq d$) denotes the finite discrete set of $k$-generators of $K$.
\end{hypothesis}

\begin{notation}[Fixed-boundary, fixed-degree cell spaces]
\label{not:pcpd-fixed-degree-cells}
Assume \lk{hypothesis.6.2.3}{Hypothesis\nobreakspace 6.2.3\null }.
Write
\[
  (\partial,\deg)\colon\Map(c_d,\Free K)\longrightarrow\Map(\partial c_d,\Free K_{\leq d-1})\times\N^{E_d(K)}
\]
for the product of the $(d-1)$-boundary map and $\deg=(\deg_{\delta_e})_{e\in E_d(K)}$, where $\deg_{\delta_e}$ is the weighted degree of \lk{definition.2.4.15}{Definition\nobreakspace 2.4.15\null } for the indicator weight $\delta_e\colon E_d(K)\to\N$.
Define
\[
  \operatorname{Cell}(K;u_-,u_+;\vec d):=\fib_{(u_-,u_+;\vec d)}(\partial,\deg)
\]
for the space of $d$-cells of $\Free K$ with boundary $(u_-,u_+)$ and generator degree vector $\vec d$.
\end{notation}

\begin{construction}[Expanded computads]
\label{con:pcpd-expanded-computads}
Let $d\geq2$, let $K\in\Cpd_d$, and write $B:=\Free K_{\leq d-1}$ and $\pi\colon\Gen_d(K)\to\Map(\partial c_d,B)$ for the attaching map of $K$ (\lk{definition.2.1.2}{Definition\nobreakspace 2.1.2\null }).
Define the $(d-1)$-source and $(d-1)$-target maps
\[
  \mathrm{src}:=(\sigma_{d-1}^-)^*\circ\pi,
  \qquad
  \mathrm{tgt}:=(\sigma_{d-1}^+)^*\circ\pi
  \colon\Gen_d(K)\longrightarrow\Map(c_{d-1},B).
\]
For every $m\geq0$, define the space-indexed attaching map
\[
  \beta_m\colon\Gen_d(K)\times\{1,\ldots,m\}
  \xrightarrow{\ \pr_1\ }\Gen_d(K)
  \xrightarrow{\ \pi\ }\Map(\partial c_d,B)
  \longrightarrow\Map(\partial c_{d-1},B),
\]
where the last map restricts along the common boundary inclusion $\partial c_{d-1}\to\partial c_d$ of the two $(d-1)$-faces of $\partial c_d$ (\lk{notation.1.1.26}{Notation\nobreakspace 1.1.26\null }, \lk{section*.57}{Lemma\nobreakspace 1.1.27\null \nobreakspace\textup{{\textup  {(i)}}\null }}).
For every $m\geq0$, define the \emph{expanded $(d-1)$-computad} $K^{(m)}:=K_{\leq d-1}[\beta_m]\in\Cpd_{d-1}$ (\lk{construction.2.8.1}{Construction\nobreakspace 2.8.1\null }, \lk{lemma.2.8.2}{Lemma\nobreakspace 2.8.2\null }), with $K^{(0)}=K_{\leq d-1}$ and $\Free K^{(0)}=B$, and write $\mathrm{in}_m\colon B\to\Free K^{(m)}$ for the canonical inclusion (\lk{section*.225}{Lemma\nobreakspace 2.8.2\null \nobreakspace\textup{{\textup  {(i)}}\null }}).
For every $m\geq0$ and every $1\leq i\leq m$, let
\[
  \bar\gamma_{m,i}\colon\Gen_d(K)\longrightarrow\Map\bigl(c_{d-1},\Free K^{(m)}\bigr)
\]
be the $i$-th component of the canonical map $\Gen_d(K)\times\{1,\ldots,m\}\to\Map(c_{d-1},\Free K^{(m)})$ over $\Map(\partial c_{d-1},\Free K^{(m)})$ with base map $(\mathrm{in}_m)_*\circ\beta_m$ (\lk{section*.226}{Lemma\nobreakspace 2.8.2\null \nobreakspace\textup{{\textup  {(ii)}}\null }}), and for every $e\in\Gen_d(K)$ write $\bar e_i:=\bar\gamma_{m,i}(e)$.
For every morphism $\theta\colon[m']\to[m]$ in $\Delta$, define the functor
\[
  \theta^*\colon\Free K^{(m)}\longrightarrow\Free K^{(m')}
\]
under $B$ via \lk{section*.225}{Lemma\nobreakspace 2.8.2\null \nobreakspace\textup{{\textup  {(i)}}\null }} by specifying, for every $1\leq i\leq m$, the map $(\theta^*)_*\circ\bar\gamma_{m,i}\colon\Gen_d(K)\to\Map(c_{d-1},\Free K^{(m')})$ over $\Map(\partial c_{d-1},\Free K^{(m')})$ as
\[
  (\theta^*)_*\circ\bar\gamma_{m,i}=
  \left\{\begin{equations*}[l'l][t]
    (\mathrm{in}_{m'})_*\circ\mathrm{tgt}, & \theta(0)\geq i,\\
    (\mathrm{in}_{m'})_*\circ\mathrm{src}, & \theta(m')\leq i-1,\\
    \bar\gamma_{m',j}, & \theta(j-1)<i\leq\theta(j),
  \end{equations*}\right.
\]
where in the third case $j\in\{1,\ldots,m'\}$ is unique and all three branches restrict on $\partial c_{d-1}$ to $(\mathrm{in}_{m'})_*\circ\beta_m(-,i)$.
This construction is functorial in $K\in\Cpd_d$: every morphism $f\colon K\to K'$ induces $f^{(m)}\colon K^{(m)}\to(K')^{(m)}$ in $\Cpd_{d-1}$ whose free functors commute with $\mathrm{in}_m$ and $\theta^*$.
\end{construction}

\begin{lemma}[Degeneracies of expanded computads are zero fibres]
\label{lem:pcpd-expanded-degeneracies}
Let $d\geq2$, let $K\in\Cpd_d$ have finite discrete top generators $E:=E_d(K)$, and use the expanded computads of \lk{construction.6.2.5}{Construction\nobreakspace 6.2.5\null }.
Let $m\geq k\geq0$ and let $q\colon[m]\twoheadrightarrow[k]$ be a surjection in $\Delta$.
For each $1\leq j\leq k$, let $i(j)\in\{1,\ldots,m\}$ be the unique index with $q(i(j)-1)=j-1<j=q(i(j))$, and set $I_{\mathrm{comp}}:=\{1,\ldots,m\}\setminus\{i(1),\ldots,i(k)\}$ (with $I_{\mathrm{comp}}=\{1,\ldots,m\}$ when $k=0$).
Then $q^*\colon\Free K^{(k)}\to\Free K^{(m)}$ induces an equivalence
\[
  q^*\colon\Map\bigl(c_{d-1},\Free K^{(k)}\bigr)
  \xrightarrow{\ \simeq\ }
  \fib_0\Bigl(\Map\bigl(c_{d-1},\Free K^{(m)}\bigr)\longrightarrow\N\Bigr)
\]
onto the zero fibre of the total $(E\times I_{\mathrm{comp}})$-degree (\lk{definition.2.4.15}{Definition\nobreakspace 2.4.15\null }).
\end{lemma}
\begin{proof}[prf:pcpd-expanded-degeneracies]
In \lk{section*.179}{Theorem\nobreakspace 2.4.13\null \nobreakspace\textup{{\textup  {(b)}}\null }}, take the positive weighting $E\to\N$, $e\mapsto1$, and write
\[
  D_m\colon\Map\bigl(c_{d-1},\Free K^{(m)}\bigr)\longrightarrow\N^m
\]
for the resulting tuple of degrees, which counts the attached generators in each position $1,\ldots,m$ (\lk{section*.180}{Theorem\nobreakspace 2.4.13\null \nobreakspace\textup{{\textup  {(c)}}\null }}).
Let $s\colon\N^m\to\N$ be the sum of the entries in positions $I_{\mathrm{comp}}$.
Then $s\circ D_m$ is the complementary degree by \lk{lemma.2.4.14}{Lemma\nobreakspace 2.4.14\null } and \lk{section*.186}{Lemma\nobreakspace 2.4.16\null \nobreakspace\textup{{\textup  {(iii)}}\null }}.

Let $z_q\colon\N^k\hookrightarrow\N^m$ insert zeros in positions $I_{\mathrm{comp}}$.
Since the entries are nonnegative, $s^{-1}(0)=z_q(\N^k)$, and therefore
\[
  \fib_0(s\circ D_m)\simeq\coprod_{\delta\in\N^k}\fib_{z_q(\delta)}(D_m).
\]
For every $\delta\in\N^k$, the map $q^*\colon\fib_\delta(D_k)\to\fib_{z_q(\delta)}(D_m)$ is the equivalence of \lk{section*.179}{Theorem\nobreakspace 2.4.13\null \nobreakspace\textup{{\textup  {(b)}}\null }}\lk{equation.2.2}{Equation\nobreakspace 2.2\null }.
Taking the coproduct over $\delta\in\N^k$ yields the asserted equivalence.
\end{proof}

\begin{notation}[The partial last row of a top-cell attachment]
\label{not:pcpd-partial-last-row}
Let $d\geq2$, let $K\in\Cpd_d$, and write $B:=\Free K_{\leq d-1}$ and $\pi\colon\Gen_d(K)\to\Map(\partial c_d,B)$ for the attaching map of $K$ (\lk{definition.2.1.2}{Definition\nobreakspace 2.1.2\null }).
Write $N_d^{\mathrm{pw}}(B,\pi):=N_dB\amalg_{\Gen_d(K)\times N_d\partial c_d}(\Gen_d(K)\times N_dc_d)$ for the pointwise $d$-cell attachment presenting $\Free K$ over $B$ (\lk{notation.2.3.3}{Notation\nobreakspace 2.3.3\null }), and define $V\in\Fun(\Delta^{\op},\Spa)$ by setting, for every $m\geq0$,
\[
  V_m:=\bigl(\Lseg_{d-1}\cdots\Lseg_1 N_d^{\mathrm{pw}}(B,\pi)\bigr)_{1^{d-1},m}.
\]
\end{notation}

\begin{lemma}[The last row of the nerve of $\Free K$ via expanded computads]
\label{lem:pcpd-lower-row-realizations}
Let $d\geq2$, let $K\in\Cpd_d$, and use the notation of \lk{construction.6.2.5}{Construction\nobreakspace 6.2.5\null } and \lk{notation.6.2.7}{Notation\nobreakspace 6.2.7\null }.
\begin{enumerate}[label=\textup{(\roman*)}]
  \item\ilb{item:pcpd-lower-row-realizations-simplicial-rows}
    For every $m\geq0$, there are equivalences
    \[
      \bigl(\Lseg_{d-1}\cdots\Lseg_1 N_d^{\mathrm{pw}}(B,\pi)\bigr)_{-,m}\simeq N_{d-1}\bigl(\Free K^{(m)}\bigr),
      \qquad
      V_m\simeq\Map\bigl(c_{d-1},\Free K^{(m)}\bigr),
    \]
    natural in $[m]\in\Delta^{\op}$ and in $K\in\Cpd_d$, under which each operator $\theta\colon[m']\to[m]$ acts by $\theta^*\colon\Free K^{(m)}\to\Free K^{(m')}$.
  \item\ilb{item:pcpd-lower-row-realizations-lower-computadicity}
    For every morphism $\theta\colon[m']\to[m]$ in $\Delta$, the functor $\theta^*\colon\Free K^{(m)}\to\Free K^{(m')}$ satisfies $\theta^*\circ\mathrm{in}_m\simeq\mathrm{in}_{m'}$, and under the canonical equivalences $(\Free K^{(m)})_{\leq d-2}\simeq B_{\leq d-2}\simeq\Free K_{\leq d-2}$ its truncation $(\theta^*)_{\leq d-2}$ is equivalent to $\Free(\id_{K_{\leq d-2}})$ and hence inert.
    Consequently, for every $0\leq k\leq d-2$ and every $m\geq0$, the canonical inclusions induce equivalences
    \[
      \Gen_k(K)\xrightarrow{\ \simeq\ }\Gen_k(B)\xrightarrow{\ \simeq\ }\Gen_k\bigl(\Free K^{(m)}\bigr).
    \]
    For every $0\leq k\leq d-2$ and every morphism $\theta\colon[m']\to[m]$ in $\Delta$, these maps satisfy the commutation relation
    \[
      \Gen_k\bigl((\theta^*)_{\leq d-2}\bigr)\circ\Gen_k\bigl((\mathrm{in}_m)_{\leq d-2}\bigr)\simeq\Gen_k\bigl((\mathrm{in}_{m'})_{\leq d-2}\bigr).
    \]
  \item\ilb{item:pcpd-lower-row-realizations-row-category}
    The simplicial space $\Lseg V$ is complete and identifies with the last row $(N_d\Free K)_{1^{d-1},\bullet}$; its space of objects is $(\Lseg V)_0\simeq V_0\simeq\Map(c_{d-1},B)$, and its space of morphisms is $(\Lseg V)_1\simeq\Map(c_d,\Free K)$, naturally in $K\in\Cpd_d$.
\end{enumerate}
\end{lemma}
\begin{proof}[prf:pcpd-lower-row-realizations]
Consider the top attachment $\Free K=B[\pi]$ of $B=\Free K_{\leq d-1}$ and its expanded attachments $B^{(m)}$ (\lk{notation.2.4.11}{Notation\nobreakspace 2.4.11\null }).
For every $m\geq0$, $B^{(m)}$ is free on $K^{(m)}$ by \lk{construction.6.2.5}{Construction\nobreakspace 6.2.5\null } and \lk{definition.2.1.2}{Definition\nobreakspace 2.1.2\null }.
The three-branch description of $\theta^*$ in \lk{section*.179}{Theorem\nobreakspace 2.4.13\null \nobreakspace\textup{{\textup  {(b)}}\null }} agrees with its description in \lk{construction.6.2.5}{Construction\nobreakspace 6.2.5\null }.

For \lk{section*.574}{\textup{{\textup  {(i)}}\null }}, \lk{lemma.2.4.12}{Lemma\nobreakspace 2.4.12\null } gives the equivalences
\[
  \bigl(\Lseg_{d-1}\cdots\Lseg_1N_d^{\mathrm{pw}}(B,\pi)\bigr)_{-,m}
  \simeq N_{d-1}\bigl(B^{(m)}\bigr)
  \simeq N_{d-1}\bigl(\Free K^{(m)}\bigr).
\]
They are natural in $[m]$, and in $K$ by functoriality of the pushouts and of the Segalifications.
Evaluation at $1^{d-1}$ gives the formula for $V_m$.

For \lk{section*.575}{\textup{{\textup  {(ii)}}\null }}, \lk{section*.179}{Theorem\nobreakspace 2.4.13\null \nobreakspace\textup{{\textup  {(b)}}\null }} gives $\theta^*\circ\mathrm{in}_m\simeq\mathrm{in}_{m'}$ and identifies its lower truncation with the identity on $B_{\leq d-2}$.
By \lk{corollary.2.4.1}{Corollary\nobreakspace 2.4.1\null } and \lk{corollary.2.6.12}{Corollary\nobreakspace 2.6.12\null }, this identity corresponds to the identity of $K_{\leq d-2}$.
Applying $\Gen_k$ for $k\leq d-2$ to the equality of lower computad maps gives the asserted agreement on generators.

For \lk{section*.576}{\textup{{\textup  {(iii)}}\null }}, $\Lseg_d$ acts pointwise in the first $d-1$ coordinates, so \lk{theorem.2.3.22}{Theorem\nobreakspace 2.3.22\null } gives the equivalences
\[
  \Lseg V
  \simeq\bigl(\Lseg_d\cdots\Lseg_1N_d^{\mathrm{pw}}(B,\pi)\bigr)_{1^{d-1},\bullet}
  \simeq(N_d\Free K)_{1^{d-1},\bullet},
\]
naturally in $K$.
Completeness of $\Lseg V$ and the formulas for its objects and morphisms are \lk{section*.180}{Theorem\nobreakspace 2.4.13\null \nobreakspace\textup{{\textup  {(c)}}\null }}.
\end{proof}

\begin{lemma}[Equivariant graded necklace normalization]
\label{lem:pcpd-graded-necklace-normalization-equivariant}
Let $E$ be a finite set, let $\vec d\in\N^E\setminus\{0\}$, and let $w\colon V\to G_{\N^E}$ be a degeneracy-invariant $\N^E$-graded simplicial space (\lk{definition.2.4.8}{Definition\nobreakspace 2.4.8\null }).
Suppose a small discrete group $\Gamma$ acts on $E$ fixing $\vec d$, and $w\colon V\to G_{\N^E}$ lifts to a morphism in $\Fun(B\Gamma,\Fun(\Delta^{\op},\Spa))$ over the induced $\Gamma$-action on $G_{\N^E}$.
Endow $\cJ_{\vec d}^{\op}$ with the induced strict $\Gamma$-action (\lk{section*.571}{Lemma\nobreakspace 6.2.2\null \nobreakspace\textup{{\textup  {(iii)}}\null }}) and let $\pi\colon\cJ_{\vec d}^{\op}\rtimes\Gamma\to\Gamma$ be the projection of \lk{construction.2.9.6}{Construction\nobreakspace 2.9.6\null }.
Then there is a diagram $V_{\cJ}\colon\mathrm{N}(\cJ_{\vec d}^{\op}\rtimes\Gamma)\to\Spa$ over $\pi^*(V_0\times V_0)$, restricting to $(T,\alpha)\mapsto V(T,\alpha)$ on $\mathrm{N}(\cJ_{\vec d}^{\op})$, whose left Kan extension $\pi_!V_{\cJ}$ along $\mathrm{N}(\pi)\colon\mathrm{N}(\cJ_{\vec d}^{\op}\rtimes\Gamma)\to B\Gamma$ satisfies the equivalence
\[
  \pi_!V_{\cJ}\xrightarrow{\ \simeq\ }(\Lseg V)_{1,\vec d}
  \qquad\text{in }\Fun(B\Gamma,\Spa)_{/(V_0\times V_0)},
\]
lifting the equivalence of \lk{section*.174}{Lemma\nobreakspace 2.4.10\null \nobreakspace\textup{{\textup  {(b)}}\null }} (with $L=E$, $M=\N^E$, and $\rho=\id$, so that $M_{\vec d}\simeq\ast$).
In particular, for every $\Gamma$-fixed pair $(u_-,u_+)\in V_0^2$, represented by $\ast\to V_0\times V_0$ in $\Fun(B\Gamma,\Spa)$, taking fibres produces a diagram $V_{\cJ}(-)(u_-,u_+)\colon\mathrm{N}(\cJ_{\vec d}^{\op}\rtimes\Gamma)\to\Spa$ restricting to $(T,\alpha)\mapsto V(T,\alpha)(u_-,u_+)$ on $\mathrm{N}(\cJ_{\vec d}^{\op})$ with an equivalence
\[
  \pi_!\bigl(V_{\cJ}(-)(u_-,u_+)\bigr)\xrightarrow{\ \simeq\ }(\Lseg V)_{1,\vec d}(u_-,u_+)
  \qquad\text{in }\Fun(B\Gamma,\Spa).
\]
\end{lemma}
\begin{proof}[prf:pcpd-graded-necklace-normalization-equivariant]
View $\Gamma$ as a one-object ordinary category with unique object $\ast$ and nerve $B\Gamma=\mathrm{N}(\Gamma)$, so that $\mathrm{N}(\Nec^{\op}\times\Gamma)\cong\mathrm{N}(\Nec^{\op})\times B\Gamma$, and let $\pr_2\colon\Nec^{\op}\times\Gamma\to\Gamma$ be the second projection.

\emph{Step~1: The category of elements.}
Let $D=\Nec^{\op}\times\Gamma$ and let $F\colon D\to\Set\hookrightarrow\Spa$ send $(T,\ast)\mapsto G_{\N^E}(T)_{\vec d}$ with $(f^{\op},g)\cdot\alpha=(g\cdot\alpha)\circ f$.
Then $\operatorname{El}(F)$ is the Grothendieck construction $\cC_{\vec d}^{\op}\rtimes\Gamma$ with forgetful projection $p\colon\cC_{\vec d}^{\op}\rtimes\Gamma\to\Nec^{\op}\times\Gamma$ (keeping $p_!\dashv p^*$ for ordinary left Kan extension and restriction along $\mathrm{N}(p)$, and writing $\widetilde p_!\dashv\widetilde p^*$ for the slice equivalence of \lk{section*.171}{Lemma\nobreakspace 2.4.9\null \nobreakspace\textup{{\textup  {(ii)}}\null }}).
Let $V(-)_{\vec d}$ be the fibre over the $\Gamma$-fixed point $\vec d$ of the total degree
\[
  V(-)\longrightarrow G_{\N^E}^{(1)}(-)\xrightarrow{\ \sum\ }\pr_2^*\N^E
  \qquad\text{in }\Fun\bigl(\mathrm{N}(\Nec^{\op}\times\Gamma),\Spa\bigr).
\]
It maps to $F$ and inherits the outer endpoint map $V(-)_{\vec d}\to\pr_2^*(V_0\times V_0)$ induced by $\partial_{\mathrm{out}}$.
Applying \lk{section*.171}{Lemma\nobreakspace 2.4.9\null \nobreakspace\textup{{\textup  {(ii)}}\null }} to $V(-)_{\vec d}\to F$ yields a diagram $V_{\cC}:=\widetilde p^*(V(-)_{\vec d}\to F)\in\Fun(\mathrm{N}(\cC_{\vec d}^{\op}\rtimes\Gamma),\Spa)$ restricting on $\mathrm{N}(\cC_{\vec d}^{\op})$ to $(T,\alpha)\mapsto\fib_\alpha(V(T)_{\vec d}\to G_{\N^E}(T)_{\vec d})=V(T,\alpha)$ and satisfying $p_!V_{\cC}\xrightarrow{\simeq}V(-)_{\vec d}$ in $\Fun(\mathrm{N}(\Nec^{\op}\times\Gamma),\Spa)$.
Let $\iota^{\op}\rtimes\Gamma\colon\cJ_{\vec d}^{\op}\rtimes\Gamma\hookrightarrow\cC_{\vec d}^{\op}\rtimes\Gamma$, let $\pi_{\cC}:=\pr_2\circ p\colon\cC_{\vec d}^{\op}\rtimes\Gamma\to\Gamma$, and put $V_{\cJ}:=V_{\cC}|_{\mathrm{N}(\cJ_{\vec d}^{\op}\rtimes\Gamma)}$.

\emph{Step~2: Comparison at the base point.}
Let $(\pr_2)_!$ and $(\pi_{\cC})_!$ be left Kan extension along $\mathrm{N}(\pr_2)$ and $\mathrm{N}(\pi_{\cC})$.
By naturality of the necklace formula (\lk{proposition.2.2.4}{Proposition\nobreakspace 2.2.4\null }) applied pointwise on $B\Gamma$, universality of colimits in $\Spa$ \cite[{Corollary~7.7.3.23, \href{https://kerodon.net/tag/05V5}{Tag\nobreakspace 05V5}}]{Lur18}, and pointwise detection of colimits and equivalences in functor categories \cite[{Proposition~7.1.8.2, \href{https://kerodon.net/tag/05QG}{Tag\nobreakspace 05QG}}]{Lur18}, we obtain the equivalences
\[
  (\pi_{\cC})_!V_{\cC}
  \simeq(\pr_2)_!p_!V_{\cC}
  \simeq(\pr_2)_!V(-)_{\vec d}
  \xrightarrow{\ \simeq\ }(\Lseg V)_{1,\vec d}
  \qquad\text{in }\Fun(B\Gamma,\Spa).
\]
For both $\cQ=\cJ_{\vec d}^{\op}$ and $\cQ=\cC_{\vec d}^{\op}$, a morphism $(x,1)\to(x',1)$ in $(\cQ\rtimes\Gamma)_{/\ast}$ has $\Gamma$-component $1$, and every object $(x,g)$ is isomorphic via $g$ to $(g\cdot x,1)$; hence the inclusion $\cQ\to(\cQ\rtimes\Gamma)_{/\ast}$ sending $x\mapsto(x,1)$ is an equivalence of ordinary categories.
By pointwise left Kan extension (\cite[{Proposition~7.3.5.1, \href{https://kerodon.net/tag/0300}{Tag\nobreakspace 0300}}]{Lur18}, \cite[{Corollary~7.3.6.3, \href{https://kerodon.net/tag/030B}{Tag\nobreakspace 030B}}]{Lur18}), evaluation at $\ast\in B\Gamma$ identifies the comparison map
\[
  \pi_!V_{\cJ}\longrightarrow(\pi_{\cC})_!V_{\cC}\xrightarrow{\ \simeq\ }(\Lseg V)_{1,\vec d}
\]
with the canonical inclusion equivalence $\colim_{\cJ_{\vec d}^{\op}}V|_{\cJ_{\vec d}^{\op}}\xrightarrow{\simeq}(\Lseg V)_{1,\vec d}$ of \lk{section*.174}{Lemma\nobreakspace 2.4.10\null \nobreakspace\textup{{\textup  {(b)}}\null }} (with $M=\N^E$, $\rho=\id$).
Because equivalences in $\Fun(B\Gamma,\Spa)$ are detected pointwise at $\ast\in B\Gamma$, the map $\pi_!V_{\cJ}\to(\Lseg V)_{1,\vec d}$ is an equivalence in $\Fun(B\Gamma,\Spa)$.

\emph{Step~3: Endpoint fibres.}
Under the adjunction $p_!\dashv p^*$, the outer endpoint map $V(-)_{\vec d}\to\pr_2^*(V_0\times V_0)$ corresponds to a morphism $V_{\cC}\to\pi_{\cC}^*(V_0\times V_0)$ restricting to $V_{\cJ}\to\pi^*(V_0\times V_0)$, whose mate $\pi_!V_{\cJ}\to V_0\times V_0$ matches $(\Lseg V)_{1,\vec d}\to V_0\times V_0$.
Thus $\pi_!V_{\cJ}\xrightarrow{\simeq}(\Lseg V)_{1,\vec d}$ is an equivalence in $\Fun(B\Gamma,\Spa)_{/(V_0\times V_0)}$.
For every $\Gamma$-fixed pair $(u_-,u_+)\in V_0^2$, taking fibres over $(u_-,u_+)$ along $V_{\cJ}\to\pi^*(V_0\times V_0)$ yields a diagram $V_{\cJ}(-)(u_-,u_+)\colon\mathrm{N}(\cJ_{\vec d}^{\op}\rtimes\Gamma)\to\Spa$ and a canonical map $\pi_!(V_{\cJ}(-)(u_-,u_+))\to(\Lseg V)_{1,\vec d}(u_-,u_+)$ in $\Fun(B\Gamma,\Spa)$.
Evaluating at $\ast\in B\Gamma$ recovers the fibre equivalence of \lk{section*.174}{Lemma\nobreakspace 2.4.10\null \nobreakspace\textup{{\textup  {(b)}}\null }} (with $M=\N^E$, $\rho=\id$), so this map is an equivalence in $\Fun(B\Gamma,\Spa)$.
\end{proof}

\begin{construction}[Bead spaces for layer decomposition]
\label{con:pcpd-layer-bead-spaces}
Assume \lk{hypothesis.6.2.3}{Hypothesis\nobreakspace 6.2.3\null } with $\vec d\neq0$, put $E:=E_d(K)$, and set
\[
  V_0:=\Map(c_{d-1},\Free K_{\leq d-1}).
\]
\begin{enumerate}[label=\textup{(\arabic*)}]
  \item
    When $d\geq2$, put $(v_-,v_+):=\partial_{d-2}(u_-)=\partial_{d-2}(u_+)$ and use the expanded computads of \lk{construction.6.2.5}{Construction\nobreakspace 6.2.5\null }.
    For every tuple $\vec\delta=(\vec d_1,\ldots,\vec d_m)\in(\N^E\setminus\{0\})^m$, let
    \[
      \operatorname{Bead}_{\vec\delta}\subseteq\Map\bigl(c_{d-1},\Free K^{(m)}\bigr)
    \]
    be the union of path components with $(d-2)$-boundary $(v_-,v_+)$ and $\deg_{\bar e_i}=\vec d_i(e)$ for every $e\in E$ and every $1\leq i\leq m$.
    For the endpoint maps $0,m\colon[0]\to[m]$ in $\Delta$, set
    \[
      \ev_0:=0^*,\qquad \ev_m:=m^*\colon\Free K^{(m)}\longrightarrow\Free K^{(0)}=\Free K_{\leq d-1}.
    \]
    For every $(w_-,w_+)\in V_0^2$, define $\operatorname{Bead}_{\vec\delta}(w_-,w_+)$ to be the fibre over $(w_-,w_+)$ of the endpoint map $\operatorname{Bead}_{\vec\delta}\to V_0\times V_0$ induced by $(\ev_0,\ev_m)$.
  \item
    When $d=1$, for every $\vec\delta\in(\N^E\setminus\{0\})^m$ and every $(w_-,w_+)\in V_0^2$, define $\operatorname{Bead}_{\vec\delta}(w_-,w_+)$ to be $\ast$ if $m=1$ and $\vec\delta=(\delta_e)$ for an edge $e\in E$ with boundary $(w_-,w_+)$, and $\varnothing$ otherwise.
  \item
    For every normalized graded necklace $(T,\alpha)\in\cJ_{\vec d}$ (\lk{notation.2.4.7}{Notation\nobreakspace 2.4.7\null }) with $T=\Delta^{m_1}\vee\cdots\vee\Delta^{m_b}$ and bead tuples $\vec\delta^{(1)},\ldots,\vec\delta^{(b)}$, set $w_0:=u_-$ and $w_b:=u_+$, and define
    \[
      \operatorname{Bead}(T,\alpha)(u_-,u_+):=
      \coprod_{(w_1,\ldots,w_{b-1})\in V_0^{b-1}}
      \prod_{t=1}^b\operatorname{Bead}_{\vec\delta^{(t)}}(w_{t-1},w_t).
    \]
  \item
    When $d\geq2$, for every $1\leq t\leq b$ and every $(w_-,w_+)\in V_0^2$, define the lower-degree balance vectors $\vec c_t^-(w_-,w_+),\vec c_t^+(w_-,w_+)\in\Z^{E_{d-1}(K)}$ by
    \begin{equation}\label{eq:pcpd-lower-degree-balance}
      \begin{equations*}[rL]
        \vec c_t^-(w_-,w_+)&:=\deg_{E_{d-1}(K)}(w_-)-\sum_{i=1}^{m_t}\sum_{e\in E}\vec d_{t,i}(e)\,\deg_{E_{d-1}(K)}\bigl(\mathrm{src}(e)\bigr),\\
        \vec c_t^+(w_-,w_+)&:=\deg_{E_{d-1}(K)}(w_+)-\sum_{i=1}^{m_t}\sum_{e\in E}\vec d_{t,i}(e)\,\deg_{E_{d-1}(K)}\bigl(\mathrm{tgt}(e)\bigr).
      \end{equations*}
    \end{equation}
\end{enumerate}
\end{construction}

\begin{theorem}[Layer decomposition of fixed-degree cell spaces]
\label{thm:pcpd-layer-decomposition}
Assume \lk{hypothesis.6.2.3}{Hypothesis\nobreakspace 6.2.3\null }, use the cell spaces $\operatorname{Cell}(K;u_-,u_+;\vec d)$ of \lk{notation.6.2.4}{Notation\nobreakspace 6.2.4\null }, and for $\vec d\neq0$ use the bead spaces of \lk{construction.6.2.10}{Construction\nobreakspace 6.2.10\null }.
\begin{enumerate}[label=\textup{(\roman*)}]
  \item\ilb{item:pcpd-layer-decomposition-zero-degree}
    If $\vec d=0$, then $\operatorname{Cell}(K;u_-,u_+;0)$ is $\ast$ if $u_-=u_+$ and $\varnothing$ otherwise.
  \item\ilb{item:pcpd-layer-decomposition-layer-decomposition}
    If $\vec d\neq0$, then the partial last row $V$ (\lk{notation.6.2.7}{Notation\nobreakspace 6.2.7\null } for $d\geq2$, or $V:=N_1^{\mathrm{pw}}(E_0(K),\partial_1)$ of \lk{notation.2.3.3}{Notation\nobreakspace 2.3.3\null } for $d=1$) carries a degeneracy-invariant $\N^{E_d(K)}$-grading $w\colon V\to G_{\N^{E_d(K)}}$ (\lk{definition.2.4.8}{Definition\nobreakspace 2.4.8\null }) with $V(T,\alpha)(u_-,u_+)\simeq\operatorname{Bead}(T,\alpha)(u_-,u_+)$ for every $(T,\alpha)\in\cJ_{\vec d}$.
    These equivalences make $\operatorname{Bead}(-)(u_-,u_+)$ a functor on $\cJ_{\vec d}^{\op}$, and its canonical cocone map is an equivalence
    \[
      \colim_{(T,\alpha)\in\cJ_{\vec d}^{\op}}\operatorname{Bead}(T,\alpha)(u_-,u_+)\xrightarrow{\ \simeq\ }\operatorname{Cell}(K;u_-,u_+;\vec d).
    \]
    The grading and the equivalences are natural in $K$, where $f\colon K\to K'$ acts on boundaries by $\Free f$ and on degree vectors and edge labels by
    \[
      (f_*\vec a)(e')=\sum_{\Gen_d(f)(e)=e'}\vec a(e).
    \]
\end{enumerate}
\end{theorem}
\begin{proof}[prf:pcpd-layer-decomposition]
Put $E:=E_d(K)$, $B:=\Free K_{\leq d-1}\in\Catn{d-1}$ and $\pi:=\partial_d$, so that $\Free K=B[\pi]$ (\lk{definition.2.1.2}{Definition\nobreakspace 2.1.2\null }).
Since $K_{\leq d-1}$ is pasting, $B$ is $0$-truncated (\lk{theorem.A.3.10}{Theorem\nobreakspace A.3.10\null }), and $V_0:=\Map(c_{d-1},B)$ and $\Map(\partial c_{d-1},B)$ are discrete.
By \lk{section*.57}{Lemma\nobreakspace 1.1.27\null \nobreakspace\textup{{\textup  {(i)}}\null }}, restriction to the two faces embeds $\Map(\partial c_d,B)$ into $V_0^2$, so the boundary $(u_-,u_+)$ may be fixed on the two faces separately.
Let $\rho\colon\mathbb F(E)\to\N^E$ be the map of commutative monoids with $e\mapsto\delta_e$ (\lk{notation.2.3.4}{Notation\nobreakspace 2.3.4\null }).

\emph{Step~1: the grading $g_\pi$ computes the degree vector.}
Let $g_\pi\colon\Free K\to\Bdeloop{d}\mathbb F(E)$ be the grading of \lk{section*.178}{Theorem\nobreakspace 2.4.13\null \nobreakspace\textup{{\textup  {(a)}}\null }}.
For every $e\in E$, the functor
\[
  \Free K\xrightarrow{\ g_\pi\ }\Bdeloop{d}\mathbb F(E)\xrightarrow{\ \Bdeloop{d}(\pr_e\circ\rho)\ }\Bdeloop{d}\N
\]
(\lk{definition.2.3.10}{Definition\nobreakspace 2.3.10\null }, \lk{lemma.2.3.9}{Lemma\nobreakspace 2.3.9\null }) has value $\delta_e(e')$ on each generator $e'\in E$, because the attached generator $e'$ has grade $e'\in\mathbb F(E)$ (\lk{section*.180}{Theorem\nobreakspace 2.4.13\null \nobreakspace\textup{{\textup  {(c)}}\null }}).
By uniqueness in \lk{lemma.2.4.14}{Lemma\nobreakspace 2.4.14\null }, it induces $\deg_{\delta_e}$ on $d$-cells (\lk{definition.2.4.15}{Definition\nobreakspace 2.4.15\null }).
Hence $\rho\circ(g_\pi)_*=\deg$ on $\Map(c_d,\Free K)$.

\emph{Step~2: assertion~\lk{section*.579}{\textup{{\textup  {(i)}}\null }}.}
The coordinates of $\rho$ sum to the cardinality, so $\rho^{-1}(0)$ is the unit component $\ast$ of $\mathbb F(E)$.
By Step~1 and \lk{section*.178}{Theorem\nobreakspace 2.4.13\null \nobreakspace\textup{{\textup  {(a)}}\null }}, the $d$-cells of $\Free K$ of degree $0$ form the space $\Map(c_d,B)$.
Iterated identity identifies it with $V_0$, and both face maps are inverse to this identification (\lk{lemma.1.1.32}{Lemma\nobreakspace 1.1.32\null }).
Hence $\operatorname{Cell}(K;u_-,u_+;0)$ is the fibre over $(u_-,u_+)$ of the diagonal $V_0\to V_0^2$ of a set, which is $\ast$ if $u_-=u_+$ and $\varnothing$ otherwise.

\emph{Step~3: the colimit in assertion~\lk{section*.580}{\textup{{\textup  {(ii)}}\null }}.}
Assume $\vec d\neq0$.
The partial last row $V$ is the simplicial space $\Map(c_{d-1},B^{(\bullet)})$ of \lk{section*.179}{Theorem\nobreakspace 2.4.13\null \nobreakspace\textup{{\textup  {(b)}}\null }}.
For $d\geq2$ this is \lk{section*.574}{Lemma\nobreakspace 6.2.8\null \nobreakspace\textup{{\textup  {(i)}}\null }}.
For $d=1$ the pointwise pushout gives $V_m=B\amalg(E\times\{1,\ldots,m\})=B^{(m)}$, where $(e,i)$ is the simplex of the edge $e$ that jumps at $i$, with the simplicial operators of \lk{section*.46}{Lemma\nobreakspace 1.1.19\null \nobreakspace\textup{{\textup  {(i)}}\null }}.
Define $w$ as the composite
\[
  w\colon V\longrightarrow G_{\mathbb F(E)}^{(1)}\xrightarrow{\ G_\rho^{(1)}\ }G_{\N^E}^{(1)}.
\]
Since $E$ is finite and every $\delta_e$ is non-zero, $w$ is degeneracy-invariant by \lk{section*.179}{Theorem\nobreakspace 2.4.13\null \nobreakspace\textup{{\textup  {(b)}}\null }}, and \lk{section*.180}{Theorem\nobreakspace 2.4.13\null \nobreakspace\textup{{\textup  {(c)}}\null }} with $L=E$ and Step~1 give the equivalence
\[
  \colim_{(T,\alpha)\in\cJ_{\vec d}^{\op}}V(T,\alpha)(u_-,u_+)\xrightarrow{\ \simeq\ }\operatorname{Cell}(K;u_-,u_+;\vec d).
\]

\emph{Step~4: the necklace fibres are the bead spaces.}
Let $m\geq1$ and $\vec\delta\in(\N^E\setminus\{0\})^m$.
For $d=1$, the simplices in $B$ have degree $0$, and $(e,i)$ has degree $\delta_e$ in slot $i$ and $0$ in the other slots.
Hence $V_{\vec\delta}$ is empty unless $m=1$ and $\vec\delta=(\delta_e)$, when it consists of the edge $e$.

For $d\geq2$, the $(i,e)$-coordinate of $w_m$ is induced by a functor $\Free K^{(m)}\to\Bdeloop{d-1}\N$ (\lk{section*.179}{Theorem\nobreakspace 2.4.13\null \nobreakspace\textup{{\textup  {(b)}}\null }}).
It vanishes on $E_{d-1}(K)$ and has value $1$ on $\bar e_i$ and $0$ on the other attached generators (\lk{section*.180}{Theorem\nobreakspace 2.4.13\null \nobreakspace\textup{{\textup  {(c)}}\null }}).
These are all the $(d-1)$-generators of $K^{(m)}$ (\lk{section*.226}{Lemma\nobreakspace 2.8.2\null \nobreakspace\textup{{\textup  {(ii)}}\null }}), so this coordinate is $\deg_{\bar e_i}$ by uniqueness in \lk{lemma.2.4.14}{Lemma\nobreakspace 2.4.14\null }.
The endpoint functors fix the $(d-2)$-skeleton (\lk{section*.575}{Lemma\nobreakspace 6.2.8\null \nobreakspace\textup{{\textup  {(ii)}}\null }}), so a bead and its two endpoints have the same $(d-2)$-boundary.
Following the joints from $u_-$ to $u_+$ shows that every bead in $V(T,\alpha)(u_-,u_+)$ has $(d-2)$-boundary $(v_-,v_+)$.

In both cases the iterated fibre product $V(T,\alpha)(u_-,u_+)$ (\lk{section*.168}{Notation\nobreakspace 2.4.7\null \nobreakspace\textup{{\textup  {(1)}}\null }}) over the set $V_0$ is the coproduct over the joints in $V_0^{b-1}$ of the products of bead fibres, which is $\operatorname{Bead}(T,\alpha)(u_-,u_+)$ (\lk{construction.6.2.10}{Construction\nobreakspace 6.2.10\null }).

\emph{Step~5: naturality.}
A map $f\colon K\to K'$ satisfies $f_*\delta_e=\delta_{\Gen_d(f)(e)}$, so $f_*\circ\rho=\rho'\circ\mathbb F(\Gen_d(f))$ for the corresponding map $\rho'$ of $K'$, and $f_*$ preserves non-zero labels.
The claim follows from naturality in $(B,E,\pi)$ in \lk{section*.179}{Theorem\nobreakspace 2.4.13\null \nobreakspace\textup{{\textup  {(b)}}\null }} and \lk{section*.180}{Theorem\nobreakspace 2.4.13\null \nobreakspace\textup{{\textup  {(c)}}\null }}.
\end{proof}

\begin{theorem}[Cell spaces of pasting computads have finite type]
\label{thm:pcpd-cell-spaces-finite-type}
Assume \lk{hypothesis.6.2.3}{Hypothesis\nobreakspace 6.2.3\null }.
\begin{enumerate}[label=\textup{(\roman*)}]
  \item\ilb{item:pcpd-cell-spaces-finite-type-non-equivariant}
    The cell space $\operatorname{Cell}(K;u_-,u_+;\vec d)$ has the homotopy type of a finite CW complex.
  \item\ilb{item:pcpd-cell-spaces-finite-type-equivariant}
    If $r$ is a prime, $C_r=\langle\sigma\rangle$ acts strictly on $K$ fixing $(u_-,u_+)$ and $\vec d$, and there exists $e_0\in E_d(K)$ with $\sigma(e_0)\neq e_0$ and $\vec d(e_0)>0$, then the homotopy orbit space $\operatorname{Cell}(K;u_-,u_+;\vec d)_{hC_r}$ has the homotopy type of a finite CW complex.
\end{enumerate}
\end{theorem}
\begin{proof}[prf:pcpd-cell-spaces-finite-type]
We prove both assertions simultaneously by induction on $d\geq1$.
For $\vec d=0$, \lk{section*.579}{Theorem\nobreakspace 6.2.11\null \nobreakspace\textup{{\textup  {(i)}}\null }} shows that $\operatorname{Cell}(K;u_-,u_+;0)$ is $\ast$ if $u_-=u_+$ and $\varnothing$ otherwise, both finite CW complexes, while \lk{section*.583}{\textup{{\textup  {(ii)}}\null }} is vacuous because no $e_0\in E_d(K)$ has $\vec d(e_0)>0$.
Assume from now on that $\vec d\neq0$, put $E:=E_d(K)$, and use the bead spaces and balance vectors of \lk{construction.6.2.10}{Construction\nobreakspace 6.2.10\null }.
By \lk{section*.569}{Lemma\nobreakspace 6.2.2\null \nobreakspace\textup{{\textup  {(i)}}\null }}, $\cJ_{\vec d}^{\op}$ is a finite poset, and \lk{section*.580}{Theorem\nobreakspace 6.2.11\null \nobreakspace\textup{{\textup  {(ii)}}\null }} gives the colimit equivalence
\[
  \colim_{J\in\cJ_{\vec d}^{\op}}\operatorname{Bead}(J)(u_-,u_+)\xrightarrow{\ \simeq\ }\operatorname{Cell}(K;u_-,u_+;\vec d).
\]

In \lk{section*.583}{\textup{{\textup  {(ii)}}\null }}, since $r$ is prime, every subgroup of $C_r$ is $\{1\}$ or $C_r$, so the stabilizer of every element of every $C_r$-set is $\{1\}$ or $C_r$.
By \lk{lemma.6.1.7}{Lemma\nobreakspace 6.1.7\null }, discrete $d$-computads with pasting $(d-1)$-skeleton are $0$-truncated in $\Cpd_d$, so the strict $C_r$-action defines a functor $BC_r\to\Cpd_d$.
For $d\geq2$, each expanded computad $K^{(m)}$ is discrete with pasting $(d-2)$-skeleton (\lk{construction.6.2.5}{Construction\nobreakspace 6.2.5\null }, \lk{section*.226}{Lemma\nobreakspace 2.8.2\null \nobreakspace\textup{{\textup  {(ii)}}\null }}, \lk{lemma.6.1.6}{Lemma\nobreakspace 6.1.6\null }), hence $0$-truncated in $\Cpd_{d-1}$, so functoriality in \lk{construction.6.2.5}{Construction\nobreakspace 6.2.5\null } induces strict $C_r$-actions on $K^{(m)}$.
By naturality in \lk{section*.580}{Theorem\nobreakspace 6.2.11\null \nobreakspace\textup{{\textup  {(ii)}}\null }} and \lk{lemma.6.2.8}{Lemma\nobreakspace 6.2.8\null }, the degeneracy-invariant graded simplicial space $w\colon V\to G_{\N^E}$ lifts to $\Fun(BC_r,\Fun(\Delta^{\op},\Spa))$ with $(u_-,u_+)\in V_0^2$ fixed by $C_r$.
By \lk{section*.571}{Lemma\nobreakspace 6.2.2\null \nobreakspace\textup{{\textup  {(iii)}}\null }} and \lk{lemma.6.2.9}{Lemma\nobreakspace 6.2.9\null }, the bead diagram extends to $V_{\cJ}(-)(u_-,u_+)\colon\mathrm{N}(\cJ_{\vec d}^{\op}\rtimes C_r)\to\Spa$ with $V_{\cJ}(J)(u_-,u_+)\simeq\operatorname{Bead}(J)(u_-,u_+)$ and left Kan extension along $\mathrm{N}(\pi)\colon\mathrm{N}(\cJ_{\vec d}^{\op}\rtimes C_r)\to BC_r$ (\lk{construction.2.9.6}{Construction\nobreakspace 2.9.6\null }) satisfying
\[
  \pi_!\bigl(V_{\cJ}(-)(u_-,u_+)\bigr)\xrightarrow{\ \simeq\ }\operatorname{Cell}(K;u_-,u_+;\vec d)
  \qquad\text{in }\Fun(BC_r,\Spa).
\]

\emph{Step~1: the base case $d=1$.}
Fix $J=(T,\alpha)\in\cJ_{\vec d}$ with $T=\Delta^{m_1}\vee\cdots\vee\Delta^{m_b}$ ($b\geq1$, and for every $1\leq t\leq b$, $m_t\geq1$).
Here $V_0=E_0(K)$ is finite discrete, so $V_0^{b-1}$ is a finite discrete set (a singleton when $b=1$).
By \lk{construction.6.2.10}{Construction\nobreakspace 6.2.10\null }, each factor $\operatorname{Bead}_{\vec\delta^{(t)}}(w_{t-1},w_t)$ is $\ast$ or $\varnothing$, so $\operatorname{Bead}(J)(u_-,u_+)$ is a finite discrete set and hence a finite CW complex.
By \lk{section*.245}{Lemma\nobreakspace 2.9.9\null \nobreakspace\textup{{\textup  {(iii)}}\null }}, $\operatorname{Cell}(K;u_-,u_+;\vec d)$ has finite CW homotopy type.

For \lk{section*.583}{\textup{{\textup  {(ii)}}\null }} at $d=1$, let $J=(T,\alpha)\in(\cJ_{\vec d})^{C_r}$ have $T=\Delta^{m_1}\vee\cdots\vee\Delta^{m_b}$, and suppose for contradiction that $\operatorname{Bead}(J)(u_-,u_+)\neq\varnothing$.
By \lk{construction.6.2.10}{Construction\nobreakspace 6.2.10\null }, for every $1\leq t\leq b$ we have $m_t=1$ and $\vec d_{t,1}=\delta_{e_t}$ for some $e_t\in E_1(K)$.
Because $\sigma$ fixes $J$, it fixes each label $\delta_{e_t}$, so $\sigma(e_t)=e_t$ for every $1\leq t\leq b$.
Hence $\vec d=\sum_{t=1}^b\delta_{e_t}$ vanishes at $e_0$, contradicting $\vec d(e_0)>0$.
Thus $\operatorname{Bead}(J)(u_-,u_+)=\varnothing$ for every $J\in(\cJ_{\vec d})^{C_r}$, and \lk{section*.244}{Lemma\nobreakspace 2.9.9\null \nobreakspace\textup{{\textup  {(ii)}}\null }} shows that $\operatorname{Cell}(K;u_-,u_+;\vec d)_{hC_r}$ has finite CW homotopy type.

\emph{Step~2: bead fibres are unions of path components of cell spaces of expanded computads.}
Now let $d\geq2$, assume both assertions in dimension $d-1$, and put $(v_-,v_+):=\partial_{d-2}(u_-)=\partial_{d-2}(u_+)$.
Fix $J=(T,\alpha)\in\cJ_{\vec d}$ with $T=\Delta^{m_1}\vee\cdots\vee\Delta^{m_b}$ ($b\geq1$, and for every $1\leq t\leq b$, $m_t\geq1$), and let $1\leq t\leq b$ and $(w_-,w_+)\in V_0^2$.
By \lk{construction.6.2.5}{Construction\nobreakspace 6.2.5\null }, the endpoint functors $\ev_0,\ev_{m_t}\colon\Free K^{(m_t)}\to\Free K_{\leq d-1}$ fix $K_{\leq d-1}$ and send $\bar e_i$ to $\mathrm{src}(e)$ and $\mathrm{tgt}(e)$, respectively.
By weight pullback in \lk{section*.186}{Lemma\nobreakspace 2.4.16\null \nobreakspace\textup{{\textup  {(iii)}}\null }}, the $E_{d-1}(K)$-degree of every $y\in\operatorname{Bead}_{\vec\delta^{(t)}}(w_-,w_+)$ equals both balance vectors $\vec c_t^-(w_-,w_+)$ and $\vec c_t^+(w_-,w_+)$ of \lk{equation.6.2}{Equation\nobreakspace 6.2\null }.
Hence the fibre is empty unless these vectors agree in a vector $\vec c_t\in\N^{E_{d-1}(K)}$.
In that case, since $V_0^2=\Map(c_{d-1},\Free K_{\leq d-1})^2$ is discrete (\lk{theorem.A.3.10}{Theorem\nobreakspace A.3.10\null }, \lk{lemma.6.1.4}{Lemma\nobreakspace 6.1.4\null }), the fibre $\operatorname{Bead}_{\vec\delta^{(t)}}(w_-,w_+)$ is a union of path components of $\operatorname{Cell}(K^{(m_t)};v_-,v_+;(\vec c_t,\vec\delta^{(t)}))$.

\emph{Step~3: finiteness of intermediate cell tuples and \lk{section*.582}{\textup{{\textup  {(i)}}\null }} for $d\geq2$.}
Set $w_0:=u_-$ and $w_b:=u_+$, and consider a tuple $\vec w=(w_1,\ldots,w_{b-1})\in V_0^{b-1}$ for which $\prod_{t=1}^b\operatorname{Bead}_{\vec\delta^{(t)}}(w_{t-1},w_t)\neq\varnothing$.
Because $\ev_0,\ev_{m_t}$ restrict to the identity on $(\Free K^{(m_t)})_{\leq d-2}\simeq\Free K_{\leq d-2}$ (\lk{section*.575}{Lemma\nobreakspace 6.2.8\null \nobreakspace\textup{{\textup  {(ii)}}\null }}), we have $\partial_{d-2}(w_t)=(v_-,v_+)$ for every $1\leq t\leq b-1$.
Moreover, by Step~2, for every $1\leq t\leq b$ the balance vectors of \lk{equation.6.2}{Equation\nobreakspace 6.2\null } satisfy $\vec c_t^-(w_{t-1},w_t)=\vec c_t^+(w_{t-1},w_t)\in\N^{E_{d-1}(K)}$.
Setting $\vec g_0:=\deg_{E_{d-1}(K)}(u_-)$ and solving $\vec c_t^+=\vec c_t^-$ recursively determines, for each $1\leq t\leq b-1$, the vector
\[
  \vec g_t:=\vec g_{t-1}+\sum_{i=1}^{m_t}\sum_{e\in E}\vec d_{t,i}(e)\Bigl(\deg_{E_{d-1}(K)}\bigl(\mathrm{tgt}(e)\bigr)-\deg_{E_{d-1}(K)}\bigl(\mathrm{src}(e)\bigr)\Bigr)\in\Z^{E_{d-1}(K)}.
\]
Then $\deg_{E_{d-1}(K)}(w_t)=\vec g_t$ for every $1\leq t\leq b-1$.

Let $\cU_J\subseteq V_0^{b-1}$ be the set of tuples $(w_1,\ldots,w_{b-1})$ such that for every $1\leq t\leq b-1$ we have $\partial_{d-2}(w_t)=(v_-,v_+)$ and $\deg_{E_{d-1}(K)}(w_t)=\vec g_t$, and for every $1\leq t\leq b$ the balance vectors $\vec c_t^-(w_{t-1},w_t)$ and $\vec c_t^+(w_{t-1},w_t)$ agree and lie in $\N^{E_{d-1}(K)}$.
When $b=1$, $V_0^0=\ast$, so $\#\cU_J\leq1$.
When $b\geq2$, if some $\vec g_t$ ($1\leq t\leq b-1$) has a negative component, then $\cU_J=\varnothing$.
Otherwise, for every $1\leq t\leq b-1$, we have $\vec g_t\in\N^{E_{d-1}(K)}$ and $w_t\in\operatorname{Cell}(K_{\leq d-1};v_-,v_+;\vec g_t)$.
Since $K_{\leq d-1}$ is finite discrete with $K_{\leq d-2}\in\Cpd_{d-2}^{\mathrm{paste}}$ (\lk{lemma.6.1.6}{Lemma\nobreakspace 6.1.6\null }), the induction hypothesis at $d-1$ gives $\operatorname{Cell}(K_{\leq d-1};v_-,v_+;\vec g_t)$ finite CW homotopy type.
Because $K_{\leq d-1}\in\Cpd_{d-1}^{\mathrm{paste}}$, the space $\operatorname{Cell}(K_{\leq d-1};v_-,v_+;\vec g_t)$ is discrete (\lk{theorem.A.3.10}{Theorem\nobreakspace A.3.10\null }, \lk{lemma.6.1.4}{Lemma\nobreakspace 6.1.4\null }), hence a finite set (\lk{section*.230}{Lemma\nobreakspace 2.9.2\null \nobreakspace\textup{{\textup  {(i)}}\null }}).
Thus $\cU_J\subseteq\prod_{t=1}^{b-1}\operatorname{Cell}(K_{\leq d-1};v_-,v_+;\vec g_t)$ is a finite set.

Every tuple outside $\cU_J$ has empty fibre by Step~2, so we obtain the equivalence
\[
  \operatorname{Bead}(J)(u_-,u_+)\simeq\coprod_{\vec w\in\cU_J}\prod_{t=1}^b\operatorname{Bead}_{\vec\delta^{(t)}}(w_{t-1},w_t).
\]
For every $\vec w\in\cU_J$ and every $1\leq t\leq b$, Step~2 identifies $\operatorname{Bead}_{\vec\delta^{(t)}}(w_{t-1},w_t)$ with a union of path components of $\operatorname{Cell}(K^{(m_t)};v_-,v_+;(\vec c_t,\vec\delta^{(t)}))$.
Since $K^{(m_t)}$ is finite discrete with $(K^{(m_t)})_{\leq d-2}=K_{\leq d-2}\in\Cpd_{d-2}^{\mathrm{paste}}$ (\lk{construction.6.2.5}{Construction\nobreakspace 6.2.5\null }, \lk{section*.226}{Lemma\nobreakspace 2.8.2\null \nobreakspace\textup{{\textup  {(ii)}}\null }}, \lk{lemma.6.1.6}{Lemma\nobreakspace 6.1.6\null }), the induction hypothesis at $d-1$ gives $\operatorname{Cell}(K^{(m_t)};v_-,v_+;(\vec c_t,\vec\delta^{(t)}))$ finite CW homotopy type.
Hence $\operatorname{Bead}(J)(u_-,u_+)$ has finite CW homotopy type for every $J\in\cJ_{\vec d}^{\op}$ by \lk{section*.230}{Lemma\nobreakspace 2.9.2\null \nobreakspace\textup{{\textup  {(i)}}\null }}.
Applying \lk{section*.245}{Lemma\nobreakspace 2.9.9\null \nobreakspace\textup{{\textup  {(iii)}}\null }} shows that $\operatorname{Cell}(K;u_-,u_+;\vec d)$ has finite CW homotopy type.

\emph{Step~4: \lk{section*.583}{\textup{{\textup  {(ii)}}\null }} for $d\geq2$.}
By \lk{section*.244}{Lemma\nobreakspace 2.9.9\null \nobreakspace\textup{{\textup  {(ii)}}\null }}, the prime-stabilizer dichotomy, and Step~3, it suffices to show that for every $C_r$-fixed $J=(T,\alpha)\in(\cJ_{\vec d})^{C_r}$, the orbit space $V_{\cJ}(J)(u_-,u_+)_{hC_r}$ has finite CW homotopy type.

Fix $J=(T,\alpha)\in(\cJ_{\vec d})^{C_r}$ with $T=\Delta^{m_1}\vee\cdots\vee\Delta^{m_b}$.
Since $V_0$ is discrete and $C_r$ fixes $J$ and $(u_-,u_+)$, the finite set $\cU_J$ inherits a strict $C_r$-action and the intermediate-cell projection $p_J\colon V_{\cJ}(J)(u_-,u_+)\to\cU_J$ is a morphism in $\Fun(BC_r,\Spa)$.
Splitting $\cU_J$ into its finitely many $C_r$-orbits decomposes $V_{\cJ}(J)(u_-,u_+)$ in $\Fun(BC_r,\Spa)$ into the finite coproduct of orbit pullbacks $E_O:=V_{\cJ}(J)(u_-,u_+)\times_{\cU_J}O$, and $(-)_{hC_r}$ preserves this finite coproduct.
Each $C_r$-orbit $O\subseteq\cU_J$ falls into one of two cases:
\begin{enumerate}[label=\textup{(\alph*)}]
  \item \emph{Free orbit $O=C_r\cdot\vec w$.}
    Since the action on $O$ is free, the stabilizer of $\vec w$ is trivial, so \lk{lemma.2.9.7}{Lemma\nobreakspace 2.9.7\null } gives
    \[
      (E_O)_{hC_r}\simeq\fib_{\vec w}(E_O\to O)\simeq\prod_{t=1}^b\operatorname{Bead}_{\vec\delta^{(t)}}(w_{t-1},w_t),
    \]
    which has finite CW homotopy type by Step~3.
  \item \emph{Fixed orbit $O=\{\vec w\}$ ($\vec w\in\cU_J^{C_r}$).}
    With $w_0=u_-$ and $w_b=u_+$, we have $\sigma(w_t)=w_t$ for every $0\leq t\leq b$.
    Because $\sum_{t=1}^b\sum_{i=1}^{m_t}\vec d_{t,i}=\vec d$ and $\vec d(e_0)>0$, there exist $1\leq t_0\leq b$ and $1\leq i_0\leq m_{t_0}$ with $\vec d_{t_0,i_0}(e_0)>0$.
    In the finite discrete $(d-1)$-computad $K^{(m_{t_0})}$, the strict $C_r$-action fixes $(v_-,v_+)$ and $(\vec c_{t_0},\vec\delta^{(t_0)})$, because $\sigma$ fixes $J$, $w_{t_0-1}$, and $w_{t_0}$, hence the balance vector \lk{equation.6.2}{Equation\nobreakspace 6.2\null }.
    Moreover, $\sigma$ moves the $(d-1)$-generator $\bar\gamma_{m_{t_0},i_0}(e_0)\in E_{d-1}(K^{(m_{t_0})})$ because $\sigma(\bar\gamma_{m_{t_0},i_0}(e_0))=\bar\gamma_{m_{t_0},i_0}(\sigma(e_0))\neq\bar\gamma_{m_{t_0},i_0}(e_0)$, and its degree is $\vec d_{t_0,i_0}(e_0)>0$.
    Put $C_0:=\operatorname{Cell}(K^{(m_{t_0})};v_-,v_+;(\vec c_{t_0},\vec\delta^{(t_0)}))$.
    By the induction hypothesis at $d-1$, $(C_0)_{hC_r}$ has finite CW homotopy type.
    Set
    \[
      X_1:=\operatorname{Bead}_{\vec\delta^{(t_0)}}(w_{t_0-1},w_{t_0}),
      \qquad
      X_2:=\prod_{t\neq t_0}\operatorname{Bead}_{\vec\delta^{(t)}}(w_{t-1},w_t),
    \]
    with $X_2=\ast$ when $b=1$.
    Since $\sigma$ fixes $(w_{t_0-1},w_{t_0})$, $X_1$ is a $C_r$-invariant union of path components of $C_0$, so $(X_1)_{hC_r}$ is a union of path components of $(C_0)_{hC_r}$ and therefore has finite CW homotopy type by \lk{section*.230}{Lemma\nobreakspace 2.9.2\null \nobreakspace\textup{{\textup  {(i)}}\null }}.
    Meanwhile, $X_2$ has finite CW homotopy type by Step~3.
    By diagonal-orbit closure (\lk{section*.240}{Corollary\nobreakspace 2.9.8\null \nobreakspace\textup{{\textup  {(i)}}\null }}), $(E_O)_{hC_r}\simeq(X_1\times X_2)_{hC_r}$ has finite CW homotopy type.
\end{enumerate}
Summing over the finitely many $C_r$-orbits of $\cU_J$ via finite coproduct closure (\lk{section*.230}{Lemma\nobreakspace 2.9.2\null \nobreakspace\textup{{\textup  {(i)}}\null }}) shows that $V_{\cJ}(J)(u_-,u_+)_{hC_r}$ has finite CW homotopy type.
This completes the induction.
\end{proof}

\section{Rigidity of pasting-labellable molecules}\label{sec:pcpd-rigidity}

We prove that every pasting-labellable molecule is rigid (\lk{theorem.6.3.5}{Theorem\nobreakspace 6.3.5\null }): a nontrivial automorphism of prime order would force $BC_r$ to split off from a finite CW complex up to homotopy, contradicting \lk{theorem.6.2.12}{Theorem\nobreakspace 6.2.12\null }.
We also obtain rigidity of gaunt atoms and Gray cubes (\lk{corollary.6.3.6}{Corollary\nobreakspace 6.3.6\null }, \lk{corollary.6.3.7}{Corollary\nobreakspace 6.3.7\null }) and two characterizations of pasting computads (\lk{corollary.6.3.8}{Corollary\nobreakspace 6.3.8\null }, \lk{corollary.6.3.10}{Corollary\nobreakspace 6.3.10\null }).

\begin{definition}[Rigid and pasting-labellable molecules]
\label{def:pcpd-pasting-labellable}
Let $m\geq0$ and let $P\in\Mol_m$ be an $m$-molecule.
\begin{enumerate}[label=\textup{(\arabic*)}]
  \item\ilb{item:pcpd-pasting-labellable-rigid-molecules}
    $P$ is \emph{rigid} if $\Aut_{\Mol_m}(P)\simeq\ast$.
  \item\ilb{item:pcpd-pasting-labellable-molecules}
    $P$ is \emph{pasting-labellable} if there exists a pasting $m$-computad $X\in\Cpd_m^{\mathrm{paste}}$ with $X(P)\neq\varnothing$.
\end{enumerate}
\end{definition}

\begin{lemma}[Faces and atoms of pasting-labellable molecules are pasting-labellable]
\label{lem:pcpd-labellable-closure}
Let $m\geq0$ and let $P\in\Mol_m$ be pasting-labellable (\lk{definition.6.3.1}{Definition\nobreakspace 6.3.1\null }).
Then every iterated face $\partial_i^\epsilon P$ ($0\leq i<m$, $\epsilon\in\{-,+\}$) and every generator support $A_e\inertto P$ ($0\leq k\leq m$, $e\in\Gen_k(P)$, \lk{proposition.3.3.4}{Proposition\nobreakspace 3.3.4\null }) is pasting-labellable.
\end{lemma}
\begin{proof}[prf:pcpd-labellable-closure]
Choose $X\in\Cpd_m^{\mathrm{paste}}$ and $g\in X(P)$.
Precomposing $\Free g\colon P\inertto\Free X$ with the inert inclusions $\partial_i^\epsilon P\inertto P$ and $A_e\inertto P$ (\lk{lemma.3.4.1}{Lemma\nobreakspace 3.4.1\null }, \lk{proposition.3.3.4}{Proposition\nobreakspace 3.3.4\null }) yields labellings of $\partial_i^\epsilon P$ in $X_{\leq i}\in\Cpd_i^{\mathrm{paste}}$ and of $A_e$ in $X_{\leq k}\in\Cpd_k^{\mathrm{paste}}$ (\lk{lemma.6.1.6}{Lemma\nobreakspace 6.1.6\null }, \lk{theorem.2.6.2}{Theorem\nobreakspace 2.6.2\null }).
\end{proof}

\begin{lemma}[Inductive rigidity step]
\label{lem:pcpd-inductive-rigidity}
Let $m\geq1$, and let $P\in\Mol_m$ be pasting-labellable (\lk{definition.6.3.1}{Definition\nobreakspace 6.3.1\null }) such that $\partial_{m-1}^\pm P$ and $\partial_{m-1}^\pm A_e$ ($e\in\Gen_m(P)$) are rigid.
Then every $\phi\in\pi_0\Aut_{\Mol_m}(P)$ that fixes every $e\in\Gen_m(P)$ equals $\id$.
\end{lemma}
\begin{proof}[prf:pcpd-inductive-rigidity]
By \lk{proposition.6.1.22}{Proposition\nobreakspace 6.1.22\null }, $\Aut_{\Mol_m}(P)$ is discrete and $\pi_0\Aut_{\Mol_m}(P)$ embeds into $\prod_{k=0}^m\Sym(\pi_0\Gen_k(P))$.
Let $\phi\in\pi_0\Aut_{\Mol_m}(P)$ fix every $e\in\Gen_m(P)$.

\emph{Step~1: $\phi$ is trivial on the source face and the atom target faces.}
Since $\phi$ fixes the mark of $P$, it restricts to an element of $\Aut_{\Mol_{m-1}}(\partial_{m-1}^-P)\simeq\ast$, hence acts trivially on $\pi_0\Gen_k(\partial_{m-1}^-P)$ for every $0\leq k<m$.
For every $e\in\Gen_m(P)$, since $\phi(e)=e$, uniqueness of active--inert factorizations (\lk{section*.88}{Proposition\nobreakspace 1.2.15\null \nobreakspace\textup{{\textup  {(vi)}}\null }}) restricts $\phi$ to an automorphism of $A_e$, hence to an element of $\Aut_{\Mol_{m-1}}(\partial_{m-1}^+A_e)\simeq\ast$, acting trivially on $\pi_0\Gen_k(\partial_{m-1}^+A_e)$ for every $0\leq k<m$.

\emph{Step~2: these faces cover the generators.}
We show that for every $R\in\Mol_m$ and every $0\leq k<m$ the induced map
\[
  \pi_0\Gen_k(\partial_{m-1}^-R)\amalg\coprod_{e\in\Gen_m(R)}\pi_0\Gen_k(\partial_{m-1}^+A_e)
  \longrightarrow\pi_0\Gen_k(R)
\]
is surjective, by induction on the generation of $R$ (\lk{theorem.3.3.7}{Theorem\nobreakspace 3.3.7\null }).
\begin{enumerate}[label=\textup{(\arabic*)}]
  \item
    If $R=\walkingid^*Q$ ($Q\in\Mol_{m-1}$), then $\partial_{m-1}^-R\simeq Q\inertto R$ induces an equivalence on $\Gen_k$ for every $0\leq k<m$ (\lk{proposition.3.2.5}{Proposition\nobreakspace 3.2.5\null }, \lk{section*.309}{Lemma\nobreakspace 3.4.1\null \nobreakspace\textup{{\textup  {(i)}}\null }}).
  \item
    If $R=\At(B^-,B^+)$ with unique top generator $e$, then $B^-=\partial_{m-1}^-R$, $B^+=\partial_{m-1}^+A_e$, and $\Gen_k(R)\simeq\Gen_k(B^-)\amalg_{\Gen_k(\partial B^-)}\Gen_k(B^+)$ (\lk{section*.276}{Theorem\nobreakspace 3.2.3\null \nobreakspace\textup{{\textup  {(ii)}}\null }}, \lk{lemma.2.1.7}{Lemma\nobreakspace 2.1.7\null }), so their $\pi_0$-images cover $\pi_0\Gen_k(R)$.
  \item
    If $R=Q_2\circ_iQ_1$ ($0\leq i<m$) glued along $S=\partial_i^+Q_1\simeq\partial_i^-Q_2$, then $\Gen_k(R)\simeq\Gen_k(Q_1)\amalg_{\Gen_k(S)}\Gen_k(Q_2)$ and $\Gen_m(R)\simeq\Gen_m(Q_1)\amalg\Gen_m(Q_2)$ (\lk{section*.277}{Theorem\nobreakspace 3.2.3\null \nobreakspace\textup{{\textup  {(iii)}}\null }}, \lk{lemma.2.1.7}{Lemma\nobreakspace 2.1.7\null }).
    If $i<m-1$, then $\partial_{m-1}^-R\simeq\partial_{m-1}^-Q_2\circ_i\partial_{m-1}^-Q_1$ (\lk{section*.312}{Lemma\nobreakspace 3.4.1\null \nobreakspace\textup{{\textup  {(iii)}}\null }\nobreakspace\textup{{\textup  {(a)}}\null }}) receives both $\partial_{m-1}^-Q_1$ and $\partial_{m-1}^-Q_2$, so the induction hypothesis on $Q_1$ and $Q_2$ covers $\pi_0\Gen_k(R)$.
    If $i=m-1$, then $\partial_{m-1}^-R\simeq\partial_{m-1}^-Q_1$ and $\partial_{m-1}^-Q_2\simeq\partial_{m-1}^+Q_1$ (\lk{section*.313}{Lemma\nobreakspace 3.4.1\null \nobreakspace\textup{{\textup  {(iii)}}\null }\nobreakspace\textup{{\textup  {(b)}}\null }}); the induction hypothesis on $Q_1$ covers $\pi_0\Gen_k(Q_1)$, hence the image of $\pi_0\Gen_k(\partial_{m-1}^-Q_2)\simeq\pi_0\Gen_k(\partial_{m-1}^+Q_1)$, and together with the induction hypothesis on $Q_2$ this covers $\pi_0\Gen_k(R)$.
\end{enumerate}
Applying Step~2 to $R=P$, Step~1 shows that $\phi$ acts trivially on $\pi_0\Gen_k(P)$ for every $0\leq k<m$, and it fixes $\Gen_m(P)$ by assumption, whence $\phi=\id$.
\end{proof}

\begin{lemma}[Equivariant pasting shadow of a labellable molecule]
\label{lem:pcpd-equivariant-pasting-shadow}
Let $n\geq0$, let $P\in\Mol_n$ be pasting-labellable (\lk{definition.6.3.1}{Definition\nobreakspace 6.3.1\null }), and let $\Gamma\leq\pi_0\Aut_{\Mol_n}(P)$ be a subgroup.
Then the truncation $K:=\tau_{\leq0}^{\Cpd_n}\Gen P$ (\lk{construction.6.1.19}{Construction\nobreakspace 6.1.19\null }) is a finite discrete pasting $n$-computad equipped with a strict $\Gamma$-action and a $\Gamma$-equivariant unit $\eta\colon\Gen P\to K$ such that:
\begin{enumerate}[label=\textup{(\roman*)}]
  \item\ilb{item:pcpd-equivariant-pasting-shadow-generators}
    for every $0\leq k\leq n$, the unit $\eta$ induces a $\Gamma$-equivariant equivalence $\pi_0\Gen_k(P)\xrightarrow{\simeq}\Gen_k(K)$ of finite discrete sets;
  \item\ilb{item:pcpd-equivariant-pasting-shadow-mark}
    the image $y:=(\Free\eta)(p_P)\in\Map(c_n,\Free K)$ of the mark $p_P\colon c_n\actto P$ is $\Gamma$-fixed, and when $n\geq1$ it satisfies $\deg_e(y)=1$ for every $e\in\Gen_n(K)$.
\end{enumerate}
\end{lemma}
\begin{proof}[prf:pcpd-equivariant-pasting-shadow]
Choose $X\in\Cpd_n^{\mathrm{paste}}$ and $g\in X(P)$.
By \lk{proposition.6.1.22}{Proposition\nobreakspace 6.1.22\null }, $\Aut_{\Mol_n}(P)$ is discrete, so the inclusion $\Gamma\hookrightarrow\pi_0\Aut_{\Mol_n}(P)$ deloops to a functor (\lk{theorem.2.6.2}{Theorem\nobreakspace 2.6.2\null }, \lk{notation.2.6.4}{Notation\nobreakspace 2.6.4\null })
\[
  B\Gamma\longrightarrow\Mol_n^{\simeq}\xrightarrow{\ \Gen\ }\Cpd_n
\]
sending $\ast\mapsto\Gen P$ and $\phi\mapsto\Gen(\phi)$.
Applying the $0$-truncation reflector $\tau_{\leq0}^{\Cpd_n}$ (\lk{construction.6.1.19}{Construction\nobreakspace 6.1.19\null }) equips $K=\tau_{\leq0}^{\Cpd_n}\Gen P$ with a $\Gamma$-action and a $\Gamma$-equivariant unit $\eta\colon\Gen P\to K$.
By \lk{proposition.6.1.20}{Proposition\nobreakspace 6.1.20\null } applied to $g\colon\Gen P\to X$, we have $K\in\Cpd_n^{\mathrm{paste}}$ with finite discrete generator sets, and for every $0\leq k\leq n$ the map $\pi_0\Gen_k(P)\to\Gen_k(K)$ induced by $\eta$ is an equivalence of finite sets.
It is $\Gamma$-equivariant because $\eta$ is.
Because $\Cpd_n^{\mathrm{paste}}$ is an ordinary category (\lk{section*.549}{Theorem\nobreakspace 6.1.12\null \nobreakspace\textup{{\textup  {(ii)}}\null }}), the $\Gamma$-action on $K$ is strict; each $\phi\in\Gamma$ acts by an automorphism $\sigma_\phi$ of $K$ satisfying $\sigma_\phi\circ\eta\simeq\eta\circ\Gen(\phi)$.

For every $\phi\in\Gamma$, since $\phi$ fixes the mark $p_P\colon c_n\actto P$ and $\Map(c_n,\Free K)$ is discrete (\lk{theorem.A.3.10}{Theorem\nobreakspace A.3.10\null }, \lk{lemma.6.1.4}{Lemma\nobreakspace 6.1.4\null }), the relation $\sigma_\phi\circ\eta\simeq\eta\circ\Gen(\phi)$ implies $(\Free\sigma_\phi)(y)=y$.
When $n\geq1$, \lk{lemma.3.4.3}{Lemma\nobreakspace 3.4.3\null } and \lk{section*.186}{Lemma\nobreakspace 2.4.16\null \nobreakspace\textup{{\textup  {(iii)}}\null }} yield $\deg_e(y)=1$ for every $e\in\Gen_n(K)\simeq\Gen_n(P)$ (\lk{section*.321}{Theorem\nobreakspace 3.4.7\null \nobreakspace\textup{{\textup  {(i)}}\null }}).
\end{proof}

\begin{theorem}[Rigidity of pasting-labellable molecules in all dimensions]
\label{thm:pcpd-all-dim-rigidity}
Let $n\geq0$ and let $P\in\Mol_n$ be a pasting-labellable $n$-molecule (\lk{definition.6.3.1}{Definition\nobreakspace 6.3.1\null }).
Then $P$ is rigid:
\[
  \Aut_{\Mol_n}(P)\simeq\ast.
\]
\end{theorem}
\begin{proof}[prf:pcpd-all-dim-rigidity]
We induct on $n\geq0$, the base $n=0$ being $\Mol_0\simeq\ast$ (\lk{lemma.3.1.18}{Lemma\nobreakspace 3.1.18\null }).
Assume $n\geq1$ and that every pasting-labellable molecule of dimension $<n$ is rigid, and let $P\in\Mol_n$ be pasting-labellable.

\emph{Step~1: a moved top generator.}
By \lk{proposition.6.1.22}{Proposition\nobreakspace 6.1.22\null }, $\Aut_{\Mol_n}(P)$ is discrete and $\pi_0\Aut_{\Mol_n}(P)$ is finite.
Suppose for contradiction that $\pi_0\Aut_{\Mol_n}(P)$ is nontrivial; by Cauchy's theorem, it contains an element $\phi$ of prime order $r$, and we set $C_r:=\langle\phi\rangle$.
By \lk{lemma.6.3.2}{Lemma\nobreakspace 6.3.2\null } and the induction hypothesis, $\partial_{n-1}^\pm P$ and $\partial_{n-1}^\pm A_e$ ($e\in\Gen_n(P)$) are rigid.
Hence \lk{lemma.6.3.3}{Lemma\nobreakspace 6.3.3\null } yields $e_0\in\Gen_n(P)$ with $\phi(e_0)\neq e_0$.

\emph{Step~2: the equivariant pasting shadow.}
Apply \lk{lemma.6.3.4}{Lemma\nobreakspace 6.3.4\null } to $P$ and $C_r=\langle\phi\rangle\leq\pi_0\Aut_{\Mol_n}(P)$.
This produces a finite discrete pasting $n$-computad $K:=\tau_{\leq0}^{\Cpd_n}\Gen P$ with $K_{\leq n-1}\in\Cpd_{n-1}^{\mathrm{paste}}$ (\lk{lemma.6.1.6}{Lemma\nobreakspace 6.1.6\null }), a strict $C_r$-action on $K$ generated by $\sigma$, and a $C_r$-equivariant unit $\eta\colon\Gen P\to K$ identifying $\Gen_n(K)\simeq\Gen_n(P)$ (\lk{section*.321}{Theorem\nobreakspace 3.4.7\null \nobreakspace\textup{{\textup  {(i)}}\null }}) with $\sigma(e_0)\neq e_0$.
Moreover, the image $y:=(\Free\eta)(p_P)\in\Map(c_n,\Free K)$ of the mark $p_P$ of $P$ is $C_r$-fixed, with $C_r$-fixed $(n-1)$-boundary $(u_-,u_+)$ and degree vector $\vec d:=(1,\ldots,1)\in\N^{E_n(K)}$ satisfying $\vec d(e_0)=1>0$.

\emph{Step~3: contradiction with the finite CW obstruction.}
By \lk{section*.583}{Theorem\nobreakspace 6.2.12\null \nobreakspace\textup{{\textup  {(ii)}}\null }} at $d=n$, the homotopy orbit space $\operatorname{Cell}(K;u_-,u_+;\vec d)_{hC_r}$ has finite CW homotopy type.
On the other hand, because $\operatorname{Cell}(K;u_-,u_+;\vec d)\subseteq\Map(c_n,\Free K)$ is a discrete set (\lk{theorem.A.3.10}{Theorem\nobreakspace A.3.10\null }, \lk{lemma.6.1.4}{Lemma\nobreakspace 6.1.4\null }) with a strict $C_r$-action fixing $y$, it admits a $C_r$-equivariant coproduct splitting
\[
  \operatorname{Cell}(K;u_-,u_+;\vec d)\simeq\{y\}\amalg\bigl(\operatorname{Cell}(K;u_-,u_+;\vec d)\setminus\{y\}\bigr)
\]
in $\Fun(BC_r,\Spa)$ with trivial $C_r$-action on $\{y\}$.
This contradicts \lk{section*.236}{Lemma\nobreakspace 2.9.4\null \nobreakspace\textup{{\textup  {(ii)}}\null }}, so $\pi_0\Aut_{\Mol_n}(P)=1$ and therefore $\Aut_{\Mol_n}(P)\simeq\ast$.
\end{proof}

\begin{corollary}[Rigidity of gaunt atoms]
\label{cor:pcpd-gaunt-atom-rigidity}
Let $n\geq0$, and let $(A,e_A)\in\Mol_n$ be an $n$-atom whose underlying free category $A\in\Free_n$ is gaunt.
Then $\Aut_{\Catn{n}}(A)\simeq\ast$.
\end{corollary}
\begin{proof}[prf:pcpd-gaunt-atom-rigidity]
Since $A\simeq\Free(\Gen A)$ is gaunt, we have $\Gen A\in\Cpd_n^{\mathrm{paste}}$ (\lk{definition.6.1.1}{Definition\nobreakspace 6.1.1\null }), so $\id_{\Gen A}$ labels $(A,e_A)$ and \lk{theorem.6.3.5}{Theorem\nobreakspace 6.3.5\null } yields $\Aut_{\Mol_n}(A,e_A)\simeq\ast$.
The fibre of $(\Catn{n})_{c_n/}^{\simeq}\to\Catn{n}^{\simeq}$ over $A$ is $\Map(c_n,A)$ (\cite[{Proposition~4.3.6.1, \href{https://kerodon.net/tag/018F}{Tag\nobreakspace 018F}}]{Lur18}, \cite[{Theorem~4.6.4.19, \href{https://kerodon.net/tag/01KU}{Tag\nobreakspace 01KU}}]{Lur18}), which is discrete (\lk{theorem.A.3.10}{Theorem\nobreakspace A.3.10\null }, \lk{lemma.6.1.4}{Lemma\nobreakspace 6.1.4\null }).
For every $\phi\in\Aut_{\Catn{n}}(A)$, the composite $\phi\circ e_A\colon c_n\actto A$ is active (\lk{section*.84}{Proposition\nobreakspace 1.2.15\null \nobreakspace\textup{{\textup  {(ii)}}\null }}), hence equivalent to $e_A$ by \lk{lemma.3.4.5}{Lemma\nobreakspace 3.4.5\null }.
Thus the forgetful map $\Aut_{\Mol_n}(A,e_A)\to\Aut_{\Catn{n}}(A)$ is an equivalence, giving $\Aut_{\Catn{n}}(A)\simeq\ast$.
\end{proof}

\begin{corollary}[Gray cubes are rigid]
\label{cor:pcpd-gray-cube-rigidity}
For every $d\geq0$, the $d$-dimensional Gray cube $c_1^{\otimes d}$ satisfies
\[
  \Aut_{\Catn{d}}\bigl(c_1^{\otimes d}\bigr)\simeq\ast.
\]
\end{corollary}
\begin{proof}[prf:pcpd-gray-cube-rigidity]
By \lk{corollary.4.4.7}{Corollary\nobreakspace 4.4.7\null }, $c_1^{\otimes d}$ is a gaunt $d$-atom for every $d\geq0$, so \lk{corollary.6.3.6}{Corollary\nobreakspace 6.3.6\null } yields $\Aut_{\Catn{d}}(c_1^{\otimes d})\simeq\ast$.
\end{proof}

\begin{corollary}[The rigidity criterion for pasting computads]
\label{cor:pcpd-rigid-criterion}
Let $n\geq0$ and let $X\in\Cpd_n$.
The following conditions are equivalent:
\begin{enumerate}[label=\textup{(\alph*)}]
  \item\ilb{item:pcpd-rigid-criterion-pasting-computad-condition}
    $X$ is a pasting $n$-computad;
  \item\ilb{item:pcpd-rigid-criterion-discreteness-rigidity-labelable-molecules}
    $X$ is discrete (\lk{definition.2.6.5}{Definition\nobreakspace 2.6.5\null }), and for every $0\leq k\leq n$ every $k$-molecule $P\in\Mol_k$ with $X(P)\neq\varnothing$ is rigid;
  \item\ilb{item:pcpd-rigid-criterion-zero-truncation-rigidity-top-dimensional-labelings}
    $X$ is $0$-truncated in $\Cpd_n$, and every $n$-molecule $P\in\Mol_n$ with $X(P)\neq\varnothing$ is rigid.
\end{enumerate}
\end{corollary}
\begin{proof}[prf:pcpd-rigid-criterion]
\emph{\lk{section*.595}{\textup{{\textup  {(a)}}\null }}$\Rightarrow$\lk{section*.596}{\textup{{\textup  {(b)}}\null }} and \lk{section*.595}{\textup{{\textup  {(a)}}\null }}$\Rightarrow$\lk{section*.597}{\textup{{\textup  {(c)}}\null }}.}
If $X\in\Cpd_n^{\mathrm{paste}}$, then $X$ is discrete and $0$-truncated (\lk{lemma.6.1.6}{Lemma\nobreakspace 6.1.6\null }, \lk{lemma.6.1.7}{Lemma\nobreakspace 6.1.7\null }), and for every $0\leq k\leq n$ we have $X_{\leq k}\in\Cpd_k^{\mathrm{paste}}$ (\lk{lemma.6.1.6}{Lemma\nobreakspace 6.1.6\null }), so every $P\in\Mol_k$ with $X(P)\neq\varnothing$ is rigid by \lk{theorem.6.3.5}{Theorem\nobreakspace 6.3.5\null }.

\emph{\lk{section*.597}{\textup{{\textup  {(c)}}\null }}$\Rightarrow$\lk{section*.595}{\textup{{\textup  {(a)}}\null }}.}
Assume \lk{section*.597}{\textup{{\textup  {(c)}}\null }}.
For every $P\in\Mol_n$, the space $X(P)=\Map_{\Cpd_n}(\Gen P,X)$ is discrete and $\Aut_{\Mol_n}(P)\simeq\ast$ whenever $X(P)\neq\varnothing$.
Hence $\Map(c_n,\Free X)$ is discrete by \lk{equation.6.1}{Equation\nobreakspace 6.1\null } (\lk{section*.270}{Proposition\nobreakspace 3.1.19\null \nobreakspace\textup{{\textup  {(ii)}}\null }}), so $X\in\Cpd_n^{\mathrm{paste}}$ by \lk{theorem.A.3.10}{Theorem\nobreakspace A.3.10\null } and \lk{lemma.6.1.4}{Lemma\nobreakspace 6.1.4\null }.

\emph{\lk{section*.596}{\textup{{\textup  {(b)}}\null }}$\Rightarrow$\lk{section*.595}{\textup{{\textup  {(a)}}\null }}.}
Assume \lk{section*.596}{\textup{{\textup  {(b)}}\null }} and induct on $0\leq k\leq n$ to show $X_{\leq k}\in\Cpd_k^{\mathrm{paste}}$, the base $k=0$ being $\Free X_{\leq0}=\Gen_0(X)$.
For $k\geq1$, given $X_{\leq k-1}\in\Cpd_{k-1}^{\mathrm{paste}}$, for every $Q\in\Mol_k$ the space $X(Q)$ is discrete by \lk{lemma.6.1.7}{Lemma\nobreakspace 6.1.7\null }, and $\Aut_{\Mol_k}(Q)\simeq\ast$ whenever $X(Q)\neq\varnothing$ by \lk{section*.596}{\textup{{\textup  {(b)}}\null }}.
Hence $\Map(c_k,\Free X_{\leq k})$ is discrete by \lk{equation.6.1}{Equation\nobreakspace 6.1\null } and $X_{\leq k}\in\Cpd_k^{\mathrm{paste}}$ by \lk{corollary.6.1.5}{Corollary\nobreakspace 6.1.5\null }.
\end{proof}

\begin{corollary}[Finite CW type of labelling stabilizers]
\label{cor:pcpd-finite-stabilizers}
Let $d\geq1$ and let $K\in\Cpd_d$ be a finite discrete $d$-computad with $K_{\leq d-1}\in\Cpd_{d-1}^{\mathrm{paste}}$.
Let $P\in\Mol_d$, let $g\in K(P)$, and put $\operatorname{Stab}_g:=\operatorname{Stab}_{\Aut_{\Mol_d}(P)}(g)$ (\lk{notation.6.1.10}{Notation\nobreakspace 6.1.10\null }).
Then $B\operatorname{Stab}_g$ has the homotopy type of a finite CW complex.
In particular, if $\operatorname{Stab}_g$ is equivalent to a finite discrete group, then $\operatorname{Stab}_g\simeq\ast$.
\end{corollary}
\begin{proof}[prf:pcpd-finite-stabilizers]
By \lk{lemma.6.1.7}{Lemma\nobreakspace 6.1.7\null }, $K(P)$ is discrete.
By \lk{equation.6.1}{Equation\nobreakspace 6.1\null } (\lk{section*.270}{Proposition\nobreakspace 3.1.19\null \nobreakspace\textup{{\textup  {(ii)}}\null }}) and \lk{section*.543}{Lemma\nobreakspace 6.1.11\null \nobreakspace\textup{{\textup  {(ii)}}\null }}, the path component of the $d$-cell labelled by $g$ in $\Map(c_d,\Free K)$ is equivalent to $B\operatorname{Stab}_g$.
Let $(u_-,u_+)\in\Map(\partial c_d,\Free K_{\leq d-1})$ and $\vec d\in\N^{E_d(K)}$ be the boundary and degree vector of this $d$-cell.
Since the product $\Map(\partial c_d,\Free K_{\leq d-1})\times\N^{E_d(K)}$ is discrete (\lk{theorem.A.3.10}{Theorem\nobreakspace A.3.10\null }, \lk{lemma.6.1.4}{Lemma\nobreakspace 6.1.4\null }), $B\operatorname{Stab}_g$ is a path component of the cell space $\operatorname{Cell}(K;u_-,u_+;\vec d)$, which has finite CW homotopy type by \lk{section*.582}{Theorem\nobreakspace 6.2.12\null \nobreakspace\textup{{\textup  {(i)}}\null }}.
If $\operatorname{Stab}_g\simeq\Gamma$ for a finite discrete group $\Gamma$, then \lk{section*.235}{Lemma\nobreakspace 2.9.4\null \nobreakspace\textup{{\textup  {(i)}}\null }} applied to this path component forces $\Gamma=1$, so $\operatorname{Stab}_g\simeq\ast$.
\end{proof}

\begin{corollary}[Pasting via finiteness of labelling stabilizers]
\label{cor:pcpd-pasting-via-stabilizers}
Let $d\geq1$ and let $K\in\Cpd_d$ be a finite discrete $d$-computad with $K_{\leq d-1}\in\Cpd_{d-1}^{\mathrm{paste}}$.
Then $K\in\Cpd_d^{\mathrm{paste}}$ if and only if for every $Q\in\Mol_d$ and every $h\in K(Q)$, the stabilizer $\operatorname{Stab}_{\Aut_{\Mol_d}(Q)}(h)$ (\lk{notation.6.1.10}{Notation\nobreakspace 6.1.10\null }) is equivalent to a finite discrete group.
\end{corollary}
\begin{proof}[prf:pcpd-pasting-via-stabilizers]
By \lk{lemma.6.1.7}{Lemma\nobreakspace 6.1.7\null }, $K(Q)$ is discrete for every $Q\in\Mol_d$.
By \lk{equation.6.1}{Equation\nobreakspace 6.1\null } (\lk{section*.270}{Proposition\nobreakspace 3.1.19\null \nobreakspace\textup{{\textup  {(ii)}}\null }}) and \lk{section*.543}{Lemma\nobreakspace 6.1.11\null \nobreakspace\textup{{\textup  {(ii)}}\null }}, every path component of $\Map(c_d,\Free K)$ has the form $B\operatorname{Stab}_h$ for some $Q\in\Mol_d$ and $h\in K(Q)$, where $\operatorname{Stab}_h:=\operatorname{Stab}_{\Aut_{\Mol_d}(Q)}(h)$.
Thus $\Map(c_d,\Free K)$ is discrete if and only if $\operatorname{Stab}_h\simeq\ast$ for every $Q\in\Mol_d$ and $h\in K(Q)$.
By \lk{corollary.6.3.9}{Corollary\nobreakspace 6.3.9\null }, this holds if and only if every $\operatorname{Stab}_h$ is equivalent to a finite discrete group.
Since $K_{\leq d-1}\in\Cpd_{d-1}^{\mathrm{paste}}$, \lk{corollary.6.1.5}{Corollary\nobreakspace 6.1.5\null } shows that this condition is equivalent to $K\in\Cpd_d^{\mathrm{paste}}$.
\end{proof}

\begin{lemma}[Degree-one scalar cells in the free $d$-scalar category]
\label{lem:pcpd-once-scalar}
For every $d\geq1$, let $Y^1_d\in\Cpd_d$ be the finite discrete $d$-computad with a single $0$-generator $v$, no generators in dimensions $1\leq k<d$, and a single $d$-generator $e$ attached along $(1^{d-1}_v,1^{d-1}_v)$.
Then
\[
  \operatorname{Cell}\bigl(Y^1_d;1^{d-1}_v,1^{d-1}_v;1\bigr)\simeq\ast.
\]
\end{lemma}
\begin{proof}[prf:pcpd-once-scalar]
Here $\Free Y^1_d\simeq\{\bullet\}\amalg_{\partial c_d}c_d$ with $\deg_e=\deg_d$ (\lk{notation.2.4.17}{Notation\nobreakspace 2.4.17\null }) and $\Map(c_{d-1},\Free Y^1_d)\simeq\Map(c_{d-1},\{\bullet\})\simeq\ast$ (\lk{corollary.2.4.1}{Corollary\nobreakspace 2.4.1\null }), so $\operatorname{Cell}(Y^1_d;1^{d-1}_v,1^{d-1}_v;1)\simeq\fib_1(\deg_d\colon\Map(c_d,\Free Y^1_d)\to\N)$.
Let $x\in\Map(c_d,\Free Y^1_d)$ satisfy $\deg_e(x)=1$; then $x\notin\im(\walkingid^*)$ (\lk{lemma.2.5.1}{Lemma\nobreakspace 2.5.1\null }).
For every decomposition $x\simeq z\circ_i y$ ($0\leq i<d$), additivity (\lk{section*.184}{Lemma\nobreakspace 2.4.16\null \nobreakspace\textup{{\textup  {(i)}}\null }}) gives $\deg_e(y)+\deg_e(z)=1$, so one factor $w$ has $\deg_e(w)=0$ and hence $w\in\im(\walkingid^*)$ (\lk{lemma.2.5.1}{Lemma\nobreakspace 2.5.1\null }).
Because $\Map(c_{d-1},\Free Y^1_d)\simeq\ast$, every $(d-1)$-cell of $\Free Y^1_d$ lies in $\im((\walkingid^{d-1-i})^*)$, giving $w\in\im((\walkingid^{d-i})^*)$; thus $x$ is primitive (\lk{definition.2.5.2}{Definition\nobreakspace 2.5.2\null }).
Conversely, \lk{proposition.2.5.3}{Proposition\nobreakspace 2.5.3\null } identifies $\gamma_{Y^1_d}\colon\Gen_d(Y^1_d)\simeq\ast\to\Map(c_d,\Free Y^1_d)$ with a monomorphism onto the primitive components, whose image $e$ has $\deg_e(e)=1$.
Hence $\operatorname{Cell}(Y^1_d;1^{d-1}_v,1^{d-1}_v;1)\simeq\ast$.
\end{proof}

\begin{remark}[Faces of pasting-labellable molecules and strict rigidity]
\label{rem:pcpd-rigidity-history}
Every gaunt molecule $P\in\Mol_m$ is pasting-labellable, witnessed by $\id_{\Gen P}\in(\Gen P)(P)$ (\lk{definition.6.1.1}{Definition\nobreakspace 6.1.1\null }, \lk{definition.6.3.1}{Definition\nobreakspace 6.3.1\null }).
Pasting-labellability is hereditary on iterated faces and supporting atoms (\lk{lemma.6.3.2}{Lemma\nobreakspace 6.3.2\null }).
For a gaunt molecule $P\in\Mol_m$ and every iterated face $\partial_i^\epsilon P\inertto P$ ($0\leq i<m$, $\epsilon\in\{-,+\}$), the induced computad morphism $\Gen(\partial_i^\epsilon P)\to\Gen(P)$ shows via \lk{proposition.6.1.17}{Proposition\nobreakspace 6.1.17\null } that $\partial_i^\epsilon P$ is gaunt if and only if $\Gen(\partial_i^\epsilon P)$ is discrete.
For molecules in regular directed complexes, Hadzihasanovic proves that every automorphism is the identity \cite[{Proposition~3.4.11}]{Had24}.
For pasting-labellable molecules, \lk{theorem.6.3.5}{Theorem\nobreakspace 6.3.5\null } gives $\Aut_{\Mol_m}(P)\simeq\ast$.
\end{remark}

\needspace{10\baselineskip}
\section{Pasting for loop-free directed complexes}
\label{sec:pcpd-loop-free-pasting}

Let $n\geq0$, and let $\Lambda$ be an augmented directed complex with a finite loop-free unital basis in degrees at most $n$.
Its atoms form a computad $X_\Lambda$, and every molecule labelled in $X_\Lambda$ is rigid (\lk{theorem.6.4.5}{Theorem\nobreakspace 6.4.5\null }).
The Pasting Theorem then identifies the free $(\infty,n)$-category on $X_\Lambda$ with the Steiner nerve $\nu\Lambda$.

For $n\geq2$, let $P$ be an $n$-molecule and let $f$ be a labelling of $P$ in $X_\Lambda$ with nonzero generator degree.
Let $x$ be the corresponding cell of $\nu\Lambda$.
The poset $\operatorname{Lay}(x)$ of valid layerings of $x$ is contractible (\lk{lemma.6.4.4}{Lemma\nobreakspace 6.4.4\null }).
The layer decomposition of \lk{theorem.6.2.11}{Theorem\nobreakspace 6.2.11\null } gives the equivalences
\[
  B\operatorname{Stab}_{\Aut_{\Mol_n}(P)}(f)
  \simeq\abs{\operatorname{Lay}(x)}
  \simeq\ast.
\]

\begin{notation}[Cells of a loop-free complex]
\label{not:pcpd-loop-free-cells}
Let $\Lambda$ be an augmented directed complex with a loop-free unital basis $E=\coprod_{j\geq0}E_j$ (\lk{proposition.A.8.2}{Proposition\nobreakspace A.8.2\null }).
Let $k\geq0$ and let $x$ be a $k$-cell of $\nu\Lambda$ (\lk{proposition.4.3.24}{Proposition\nobreakspace 4.3.24\null }).
For every $j\geq0$, every $y\in\Z[E_j]$ and every $g\in E_j$, write $y(g)$ for the coefficient of $g$ in $y$.
Write $\vec d\in\N^{E_k}$ and $S\subseteq E_k$ for the degree vector and support of the top chain:
\[
  x_k^-=x_k^+=\sum_{e\in E_k}\vec d(e)e,
  \qquad
  S:=\{e\in E_k:\vec d(e)\neq0\}.
\]
For $k\geq1$, use the following notation.
\begin{enumerate}[label=\textup{(\arabic*)}]
  \item
    Put $u_-:=x^-_{k-1}$ and $u_+:=x^+_{k-1}$.
  \item
    For every $e\in E_k$, put $e^\pm:=\langle e\rangle^\pm_{k-1}$.
  \item
    For every $e,e'\in S$, write $e\prec e'$ if there exists $g\in E_{k-1}$ with
    \[
      e^+(g)>0,\qquad (e')^-(g)>0.
    \]
\end{enumerate}
\end{notation}

\begin{lemma}[Cells of loop-free complexes have no repetitions]
\label{lem:pcpd-loop-free-multiplicity}
Let $\Lambda$, $k$, $x$ and $\vec d$ be as in \lk{notation.6.4.1}{Notation\nobreakspace 6.4.1\null }.
\begin{enumerate}[label=\textup{(\roman*)}]
  \item\ilb{item:pcpd-loop-free-multiplicity-one}
    For every $e\in E_k$, $\vec d(e)\in\{0,1\}$.
  \item\ilb{item:pcpd-loop-free-multiplicity-faces}
    If $k\geq1$, then for every $g\in E_{k-1}$,
    \[
      u_-(g)+\sum_{e\in E_k}\vec d(e)e^+(g)\leq1,
      \qquad
      \sum_{e\in E_k}\vec d(e)e^-(g)\leq1.
    \]
\end{enumerate}
\end{lemma}
\begin{proof}[prf:pcpd-loop-free-multiplicity]
\emph{Assertion~\lk{section*.602}{\textup{{\textup  {(i)}}\null }}.}
Every term of the table of $x$ is a sum of distinct basis elements (\lk{proposition.A.8.5}{Proposition\nobreakspace A.8.5\null }).

\emph{Assertion~\lk{section*.603}{\textup{{\textup  {(ii)}}\null }}.}
Assume $k\geq1$.
The relation $\prec$ has no directed cycles (\lk{section*.3108}{Proposition\nobreakspace A.8.2\null \nobreakspace\textup{{\textup  {(iii)}}\null }}), and no loops since $e^+\wedge e^-=0$ for every $e\in E_k$.
Choose an enumeration $e_1,\ldots,e_r$ of $S$ such that, for every $1\leq i,j\leq r$, $e_i\prec e_j$ implies $i<j$.
For every $0\leq i\leq r$, put
\[
  a_i:=u_-+\sum_{j=1}^i\vec d(e_j)(e_j^+-e_j^-).
\]

\emph{Step~1: each $a_i$ is the top chain of a $(k-1)$-cell.}
For every $e\in E_k$, $de=e^+-e^-$ (\lk{section*.3106}{Proposition\nobreakspace A.8.2\null \nobreakspace\textup{{\textup  {(i)}}\null }}, \lk{section*.3107}{Proposition\nobreakspace A.8.2\null \nobreakspace\textup{{\textup  {(ii)}}\null }}).
Hence $da_i=du_-$ if $k\geq2$, and $\epsilon a_i=\epsilon u_-=1$ if $k=1$.
With the lower rows of the source of $x$ fixed, it remains to show that $a_i\geq0$ (\lk{proposition.4.3.24}{Proposition\nobreakspace 4.3.24\null }).

Let $g\in E_{k-1}$.
Every generator that creates $g$ precedes every generator that consumes $g$.
Hence the sequence
\[
  u_-(g)=a_0(g),\ a_1(g),\ldots,\ a_r(g)=u_+(g)
\]
is weakly increasing up to some index and weakly decreasing thereafter.
Both endpoints are nonnegative.
Thus every term is nonnegative.

\emph{Step~2: the maximum multiplicity is at most $1$.}
Each intermediate cell has coefficients at most $1$ (\lk{proposition.A.8.5}{Proposition\nobreakspace A.8.5\null }).
The maximum of the sequence therefore satisfies
\[
  u_-(g)+\sum_{e\in E_k}\vec d(e)e^+(g)
  =\max_{0\leq i\leq r}a_i(g)\leq1.
\]
Since $u_+(g)\geq0$, we obtain
\[
  \sum_{e\in E_k}\vec d(e)e^-(g)
  =\max_{0\leq i\leq r}a_i(g)-u_+(g)\leq1.
\]
\end{proof}

\begin{definition}[Valid layerings]
\label{def:pcpd-loop-free-layerings}
Let $k$, $x$, $S$ and $u_\pm$ be as in \lk{notation.6.4.1}{Notation\nobreakspace 6.4.1\null }, with $k\geq1$ and $S\neq\varnothing$.
For every $T\subseteq S$, put
\[
  a(T):=u_-+\sum_{e\in T}(e^+-e^-).
\]
A \emph{layering} of $x$ is a chain
\[
  C=\{\varnothing=S_0\subsetneq\cdots\subsetneq S_b=S\}.
\]
It is \emph{valid} if, for every $1\leq t\leq b$,
\[
  a(S_{t-1})-\sum_{e\in S_t\setminus S_{t-1}}e^-\geq0.
\]
Write $\operatorname{Lay}(x)$ for the poset of valid layerings of $x$, ordered by inclusion.
\end{definition}

\begin{lemma}[Valid layerings form a contractible poset]
\label{lem:pcpd-loop-free-layerings}
Let $x$ be as in \lk{definition.6.4.3}{Definition\nobreakspace 6.4.3\null }.
\begin{enumerate}[label=\textup{(\roman*)}]
  \item\ilb{item:pcpd-loop-free-layerings-order}
    A layering $C$ is valid if and only if, for every $e,e'\in S$ with $e\prec e'$, some $T\in C$ satisfies $e\in T$ and $e'\notin T$.
    Every refinement of a valid layering is valid.
  \item\ilb{item:pcpd-loop-free-layerings-contractible}
    The poset $\operatorname{Lay}(x)$ is contractible.
\end{enumerate}
\end{lemma}
\begin{proof}[prf:pcpd-loop-free-layerings]
\emph{Assertion~\lk{section*.605}{\textup{{\textup  {(i)}}\null }}.}
The top chain of $x$ is $\sum_{e\in S}e$ (\lk{section*.602}{Lemma\nobreakspace 6.4.2\null \nobreakspace\textup{{\textup  {(i)}}\null }}).
Let $C$ be a layering of $x$ and let $g\in E_{k-1}$.
For every $1\leq t\leq b$, the coefficient of $g$ in the validity inequality is
\[
  u_-(g)+\sum_{e\in S_{t-1}}e^+(g)
  -\sum_{e\in S_t}e^-(g).
\]
The last sum is at most $1$ (\lk{section*.603}{Lemma\nobreakspace 6.4.2\null \nobreakspace\textup{{\textup  {(ii)}}\null }}).
If no element of $S$ consumes $g$, the coefficient is nonnegative.
Otherwise there is a unique $e'\in S$ with $(e')^-(g)=1$.

\begin{enumerate}[label=\textup{(\alph*)}]
  \item
    Suppose $u_-(g)=1$.
    For every $e\in S$, $e^+(g)=0$ (\lk{section*.603}{Lemma\nobreakspace 6.4.2\null \nobreakspace\textup{{\textup  {(ii)}}\null }}).
    For every $1\leq t\leq b$, the coefficient is nonnegative.
  \item
    Suppose $u_-(g)=0$.
    The target coefficient satisfies
    \[
      0\leq u_+(g)=\sum_{e\in S}e^+(g)-1.
    \]
    Hence there is a unique $e\in S$ with $e^+(g)>0$ (\lk{section*.603}{Lemma\nobreakspace 6.4.2\null \nobreakspace\textup{{\textup  {(ii)}}\null }}).
    For this $e$, $e^+(g)=1$.
    Nonnegativity at every cut is equivalent to the condition
    \[
      \forall\,1\leq t\leq b,\qquad
      e'\in S_t\ \Longrightarrow\ e\in S_{t-1}.
    \]
    Equivalently, some $T\in C$ satisfies $e\in T$ and $e'\notin T$.
\end{enumerate}
As $g$ varies, the pairs $(e,e')$ in the second case are exactly those with $e\prec e'$.
This proves the criterion.
Every refinement preserves the separating subsets $T$.

\emph{Assertion~\lk{section*.606}{\textup{{\textup  {(ii)}}\null }}.}
Consider the open convex set
\[
  Y:=\{y\in\R^S:
  \forall e,e'\in S,\ e\prec e'\Rightarrow y_e<y_{e'}\}.
\]
It is nonempty because $\prec$ has no directed cycles (\lk{section*.3108}{Proposition\nobreakspace A.8.2\null \nobreakspace\textup{{\textup  {(iii)}}\null }}).

For every $y\in\R^S$, write $C(y)$ for the chain of its sublevel sets, including $\varnothing$ and $S$.
Every layering has the form $C(y)$.
By \lk{section*.605}{\textup{{\textup  {(i)}}\null }}, $C(y)$ is valid if and only if $y\in Y$.

For every $C\in\operatorname{Lay}(x)$, put
\[
  U_C:=\{y\in\R^S:C\subseteq C(y)\}.
\]
Then $U_C\subseteq Y$ by \lk{section*.605}{\textup{{\textup  {(i)}}\null }}.
The set $U_C$ is nonempty.
It is open and convex, since its defining inequalities are
\[
  \forall T\in C,\quad
  \forall e\in T,\quad
  \forall e'\in S\setminus T,\qquad y_e<y_{e'}.
\]
For every $y\in Y$, the poset
\[
  \{C\in\operatorname{Lay}(x):y\in U_C\}
\]
has greatest element $C(y)$.
Applying \lk{theorem.A.12.2}{Theorem\nobreakspace A.12.2\null } to the one-point stratification gives the equivalences
\begin{equations*}[rL]
  \ast
  &\simeq\Sing Y\\
  &\simeq\colim_{C\in\operatorname{Lay}(x)^{\op}}\Sing U_C\\
  &\simeq\abs{\operatorname{Lay}(x)^{\op}}
   \simeq\abs{\operatorname{Lay}(x)}.
\end{equations*}
\end{proof}

We now identify these layerings in the layer decomposition of a free category.

\begin{theorem}[Pasting for loop-free directed complexes]
\label{thm:pcpd-loop-free-pasting}
Let $n\geq0$, and let $\Lambda$ be an augmented directed complex with a finite loop-free unital basis $E=\coprod_{k=0}^n E_k$ (\lk{proposition.A.8.2}{Proposition\nobreakspace A.8.2\null }).
There exists a discrete computad $X_\Lambda\in\Cpd_n$ with the following properties.
\begin{enumerate}[label=\textup{(\roman*)}]
  \item\ilb{item:pcpd-loop-free-pasting-rigidity}
    For every $0\leq k\leq n$, $\Gen_k(X_\Lambda)=E_k$.
    Every molecule labelled by $X_\Lambda$ is rigid (\lk{section*.585}{Definition\nobreakspace 6.3.1\null \nobreakspace\textup{{\textup  {(1)}}\null }}).
  \item\ilb{item:pcpd-loop-free-pasting-skeleta}
    The computad $X_\Lambda$ is pasting and $X_\Lambda^{\mathrm{str}}$ is a homotopy $n$-polygraph.
    The assignment $e\mapsto\langle e\rangle$ induces an equivalence
    \[
      \Free X_\Lambda\xrightarrow{\ \simeq\ }\nu\Lambda
      \qquad\text{in }\Catn{n},
    \]
    with $\nu\Lambda$ gaunt.
    For every $0\leq k\leq n$, it induces an isomorphism
    \[
      \Free_{\Pol_k}\bigl((X_\Lambda^{\mathrm{str}})_{\leq k}\bigr)
      \xrightarrow{\ \cong\ }(\nu\Lambda)_{\leq k}.
    \]
\end{enumerate}
\end{theorem}
\begin{proof}[prf:pcpd-loop-free-pasting]
We induct on $n$ for all augmented directed complexes with a finite loop-free unital basis in degrees at most $n$.
The inductive step reduces rigidity to the contractibility of the nonempty fixed-boundary, fixed-degree cell spaces.

For $n=0$, unitality gives $\epsilon e=1$ for every $e\in E_0$.
Thus $\nu\Lambda=E_0$.
Take $X_\Lambda=E_0$.
Rigidity follows from $\Mol_0\simeq\ast$ (\lk{lemma.3.1.18}{Lemma\nobreakspace 3.1.18\null }).

Assume $n\geq1$ and the theorem in dimension $n-1$.
For every $1\leq j\leq n$, write $\Lambda_{<j}$ for the subcomplex on $\coprod_{k<j}E_k$.
The restricted basis is loop-free and unital.
The table description of cells (\lk{proposition.4.3.24}{Proposition\nobreakspace 4.3.24\null }) gives
\[
  \nu(\Lambda_{<j})=(\nu\Lambda)_{\leq j-1}.
\]

\emph{Step~1: the computad $X_\Lambda$.}
By induction, $X_{\Lambda_{<n}}$ is pasting with free category $\nu(\Lambda_{<n})$.
Define the finite discrete computad
\[
  X_\Lambda:=
  \bigl(X_{\Lambda_{<n}},E_n,e\mapsto\partial\langle e\rangle\bigr)
  \in\Cpd_n.
\]
Its $(n-1)$-skeleton is pasting by induction.
Every molecule of dimension less than $n$ that it labels is rigid by the induction hypothesis.

For $n=1$, the computad $X_\Lambda$ is pasting (\lk{corollary.6.1.14}{Corollary\nobreakspace 6.1.14\null }).
Every molecule that it labels is rigid (\lk{theorem.6.3.5}{Theorem\nobreakspace 6.3.5\null }).
Steps~2--5 treat $n\geq2$.
Step~6 applies for every $n\geq1$.

\emph{Step~2: the expanded computads have free categories $\nu(\Lambda^{(m)})$.}
Let $m\geq0$.
For every $e\in E_n$ and every $1\leq i\leq m$, adjoin to $\Lambda_{<n}$ a basis element $x_{e,i}$ of degree $n-1$ with
\[
  dx_{e,i}=de^-=de^+,
  \qquad
  e^\pm=\langle e\rangle^\pm_{n-1}.
\]
Write $\Lambda^{(m)}$ for the resulting complex.

For every $0\leq j\leq n-2$, the recursion for atoms gives
\[
  \langle x_{e,i}\rangle^\pm_j
  =\langle e\rangle^\pm_j
\]
(\lk{section*.3107}{Proposition\nobreakspace A.8.2\null \nobreakspace\textup{{\textup  {(ii)}}\null }}).
Hence the basis of $\Lambda^{(m)}$ is unital.
For $j\leq n-2$, the relation defining $<_j$ is the pullback of the relation for $\Lambda$ along the map fixing the old basis elements and sending $x_{e,i}$ to $e$.
It therefore generates a strict partial order.
For $j\geq n-1$, no basis element has degree greater than $j$.
Thus $\Lambda^{(m)}$ has a finite loop-free unital basis.

We claim that $X_{\Lambda^{(m)}}$ is the expanded computad $X_\Lambda^{(m)}$ of \lk{construction.6.2.5}{Construction\nobreakspace 6.2.5\null }.
Both computads have $(n-2)$-skeleton $X_{\Lambda_{<n-1}}$ and set of $(n-1)$-generators
\[
  E_{n-1}\amalg(E_n\times\{1,\ldots,m\}).
\]
The attaching maps agree on $E_{n-1}$.
For every $e\in E_n$ and every $1\leq i\leq m$, the lower rows of $\langle x_{e,i}\rangle$ give the common boundary of $e^-$ and $e^+$.
The induction hypothesis therefore gives the equivalence
\[
  \Free X_\Lambda^{(m)}\simeq\nu(\Lambda^{(m)}).
\]

Let $\theta\colon[m']\to[m]$ be a morphism in $\Delta$.
Under this identification, $\theta^*$ is the nerve of the chain map $\Lambda^{(m)}\to\Lambda^{(m')}$ that fixes $\Lambda_{<n}$ and has values
\[
  x_{e,i}\longmapsto
  \left\{\begin{equations*}[l'l][t]
    e^+,     & \theta(0)\geq i,\\
    e^-,     & \theta(m')<i,\\
    x_{e,j}, & \theta(j-1)<i\leq\theta(j).
  \end{equations*}\right.
\]
Indeed, the two functors agree on $\nu(\Lambda_{<n})$ and on the new generators (\lk{construction.6.2.5}{Construction\nobreakspace 6.2.5\null }).

A composite along $j$-cells is the sum of the tables minus their common $j$-boundary (\cite[{Definitions~2.6 and~2.8}]{Ste04}).
In particular, the rows above degree $j$ add.
Identities append a zero top row.
Hence the coefficient of $x_{e,i}$ in the top chain is additive and vanishes on identities.
Under the presentation by all $(n-1)$-generators over $\Free X_{\Lambda_{<n-1}}$, this coefficient is the degree of the generator $x_{e,i}$ (\lk{lemma.2.4.14}{Lemma\nobreakspace 2.4.14\null }).

\emph{Step~3: a bead space is a point or empty.}
Let $(u_-,u_+)$ be a parallel pair of $(n-1)$-cells of $\nu\Lambda$.
Let $0\neq\vec d\in\N^{E_n}$.
Use the bead spaces of \lk{construction.6.2.10}{Construction\nobreakspace 6.2.10\null }.
Fix the common lower rows of $u_-$ and $u_+$.
We identify each $(n-1)$-cell with these lower rows with its top chain.

Let $m\geq1$, let $\vec\delta=(\vec d_1,\ldots,\vec d_m)\in(\N^{E_n}\setminus\{0\})^m$, and let $w_-,w_+$ have the fixed lower rows.
In the following sums, $1\leq i\leq m$ and $e\in E_n$.
A cell of $\operatorname{Bead}_{\vec\delta}(w_-,w_+)$ has top chain $z$ of the form
\begin{equations*}[rCl]
  z   &=& h+\sum_{i,e}\vec d_i(e)x_{e,i},\qquad h\geq0,\\
  w_- &=& h+\sum_{i,e}\vec d_i(e)e^-,\\
  w_+ &=& h+\sum_{i,e}\vec d_i(e)e^+.
\end{equations*}
These equations determine $h$ and $z$.
Conversely, suppose that
\[
  h:=w_--\sum_{i,e}\vec d_i(e)e^-\geq0,
  \qquad
  w_+=w_-+\sum_{i,e}\vec d_i(e)de.
\]
Then $z\geq0$ and
\[
  dz=dh+\sum_{i,e}\vec d_i(e)de^-=dw_-.
\]
Hence $z$ and the fixed lower rows form a cell with endpoints $w_-$ and $w_+$.
The bead space is therefore a point under these two conditions and empty otherwise.

Let $(\mathbf v,C)\in\cP_{\vec d}$ correspond to a normalized graded necklace (\lk{section*.569}{Lemma\nobreakspace 6.2.2\null \nobreakspace\textup{{\textup  {(i)}}\null }}).
Write
\[
  C=\{0=\vec q_0<\cdots<\vec q_b=\vec d\}.
\]
For every $0\leq t\leq b$, the top chain at the $t$-th joint must be
\[
  w_t:=u_-+\sum_{e\in E_n}\vec q_t(e)de.
\]
For every $1\leq t\leq b$, the condition on the $t$-th bead is
\begin{equation}\label{eq:pcpd-loop-free-bead}
  w_{t-1}
  -\sum_{e\in E_n}(\vec q_t-\vec q_{t-1})(e)e^-
  \geq0.
\end{equation}
Under these inequalities, each $w_t$ is nonnegative and $dw_t=du_-$.
Hence the $w_t$ give cells with the fixed lower rows.
Thus $\operatorname{Bead}(\mathbf v,C)(u_-,u_+)$ is a point if $w_b=u_+$ and all the inequalities \lk{equation.6.3}{Equation\nobreakspace 6.3\null } hold.
Otherwise it is empty.

\emph{Step~4: the nonempty cell spaces are contractible.}
If
\[
  u_+\neq u_-+\sum_{e\in E_n}\vec d(e)de,
\]
every bead space is empty.
The cell space is then empty (\lk{section*.580}{Theorem\nobreakspace 6.2.11\null \nobreakspace\textup{{\textup  {(ii)}}\null }}).

Suppose equality holds.
Then $u_\pm$ and the top chain $\sum_{e\in E_n}\vec d(e)e$ form an $n$-cell $x$ of $\nu\Lambda$ (\lk{proposition.4.3.24}{Proposition\nobreakspace 4.3.24\null }).
For every $e\in E_n$, $\vec d(e)\in\{0,1\}$ (\lk{section*.602}{Lemma\nobreakspace 6.4.2\null \nobreakspace\textup{{\textup  {(i)}}\null }}).
Let $S$ be the support of $\vec d$.
Identify each $\vec q\leq\vec d$ with its support in $S$.
Under this identification, \lk{equation.6.3}{Equation\nobreakspace 6.3\null } is the validity condition of \lk{definition.6.4.3}{Definition\nobreakspace 6.4.3\null }.

Consider the subposet
\[
  \cP_{\vec d}^{\mathrm{val}}
  :=\{(\mathbf v,C)\in\cP_{\vec d}:C\in\operatorname{Lay}(x)\}.
\]
The bead diagram is a point on $(\cP_{\vec d}^{\mathrm{val}})^{\op}$ and empty elsewhere.
The subposet $(\cP_{\vec d}^{\mathrm{val}})^{\op}$ is a cosieve (\lk{section*.605}{Lemma\nobreakspace 6.4.4\null \nobreakspace\textup{{\textup  {(i)}}\null }}).
The layer decomposition (\lk{section*.580}{Theorem\nobreakspace 6.2.11\null \nobreakspace\textup{{\textup  {(ii)}}\null }}) gives the equivalences
\[
  \operatorname{Cell}(X_\Lambda;u_-,u_+;\vec d)
  \simeq\colim_{(\cP_{\vec d}^{\mathrm{val}})^{\op}}\ast
  \simeq\abs{\cP_{\vec d}^{\mathrm{val}}}.
\]

We show that the projection
\[
  p\colon\cP_{\vec d}^{\mathrm{val}}
  \longrightarrow\operatorname{Lay}(x)^{\op},
  \qquad
  (\mathbf v,C)\longmapsto C
\]
is initial.
Let $C_0\in\operatorname{Lay}(x)$.
The comma poset is
\[
  (p\downarrow C_0)
  =\{(\mathbf v,C)\in\cP_{\vec d}^{\mathrm{val}}:C_0\subseteq C\}.
\]
The monotone map $(\mathbf v,C)\mapsto(\mathbf v,C_0)$ satisfies
\[
  (\mathbf v,C)\leq(\mathbf v,C_0).
\]
It retracts the realization of the comma poset onto that of the subposet
\[
  \{(\mathbf v,C_0):\mathbf v\supseteq C_0\}.
\]
This subposet has least element $(C_0,C_0)$.
Hence $p$ is initial (\lk{section*.3053}{Proposition\nobreakspace A.1.3\null \nobreakspace\textup{{\textup  {(ii)}}\null }}).
We obtain the equivalences
\[
  \abs{\cP_{\vec d}^{\mathrm{val}}}
  \simeq\abs{\operatorname{Lay}(x)^{\op}}
  \simeq\ast
\]
by \lk{section*.606}{Lemma\nobreakspace 6.4.4\null \nobreakspace\textup{{\textup  {(ii)}}\null }}.

For $\vec d=0$, the cell space is a point if $u_-=u_+$ and empty otherwise (\lk{section*.579}{Theorem\nobreakspace 6.2.11\null \nobreakspace\textup{{\textup  {(i)}}\null }}).
Thus every nonempty fixed-boundary, fixed-degree cell space is contractible.

\emph{Step~5: every labelled molecule is rigid.}
Let $P\in\Mol_n$ and let $f\in X_\Lambda(P)$.
Let $(u_-,u_+)$ and $\vec d$ be the boundary and degree vector of the $n$-cell labelled by $f$.
The space $X_\Lambda(P)$ is discrete (\lk{lemma.6.1.7}{Lemma\nobreakspace 6.1.7\null }).
The boundary and degree vector take values in discrete sets.

The classifying space of the stabilizer of $f$ is the component of this cell in its fixed-boundary, fixed-degree cell space (\lk{section*.270}{Proposition\nobreakspace 3.1.19\null \nobreakspace\textup{{\textup  {(ii)}}\null }}, \lk{section*.543}{Lemma\nobreakspace 6.1.11\null \nobreakspace\textup{{\textup  {(ii)}}\null }}).
For $\vec d\neq0$, let $x$ be the cell of $\nu\Lambda$ of Step~4.
That step gives the equivalences
\[
  B\operatorname{Stab}_{\Aut_{\Mol_n}(P)}(f)
  \simeq\operatorname{Cell}(X_\Lambda;u_-,u_+;\vec d)
  \simeq\abs{\operatorname{Lay}(x)}
  \simeq\ast.
\]
For $\vec d=0$, the nonempty cell space is a point.
Hence every labelling stabilizer is contractible.
The Pasting Theorem gives $X_\Lambda\in\Cpd_n^{\mathrm{paste}}$ (\lk{section*.545}{Theorem\nobreakspace 6.1.12\null \nobreakspace\textup{{\textup  {(i)}}\null }}).
Every molecule that $X_\Lambda$ labels is rigid (\lk{theorem.6.3.5}{Theorem\nobreakspace 6.3.5\null }).

\emph{Step~6: the atoms induce the free-category comparison.}
Let $n\geq1$.
The strictification $X_\Lambda^{\mathrm{str}}$ is a homotopy $n$-polygraph (\lk{section*.549}{Theorem\nobreakspace 6.1.12\null \nobreakspace\textup{{\textup  {(ii)}}\null }}).
The comparison of the Pasting Theorem is the equivalence
\[
  \alpha_{X_\Lambda}\colon
  \Free X_\Lambda\xrightarrow{\ \simeq\ }
  \Free_{\Pol_n}(X_\Lambda^{\mathrm{str}}).
\]
It identifies the generators and their attaching maps in each dimension.

By induction, the free strict category of the $(n-1)$-skeleton is $\nu(\Lambda_{<n})$.
For every $e\in E_n$, the attaching map of $e$ is $\partial\langle e\rangle$.
Hence the inclusion $\nu(\Lambda_{<n})\subseteq\nu\Lambda$ and the atoms define the strict functor
\[
  \Free_{\Pol_n}(X_\Lambda^{\mathrm{str}})
  \longrightarrow\nu\Lambda,
  \qquad e\longmapsto\langle e\rangle.
\]
The generators generate the source under composition.
The functor restricts to a dimension-preserving bijection from the generators onto the atoms.
It is an isomorphism (\lk{proposition.4.3.26}{Proposition\nobreakspace 4.3.26\null }).
In particular, $\nu\Lambda$ is gaunt.
For every $0\leq k\leq n$, discarding the cells of dimension greater than $k$ gives the asserted skeletal isomorphism.
\end{proof}

The skeletal isomorphisms also identify the effect of a strict cell attachment on the discrete nerve.

\begin{corollary}[The discrete nerve preserves cell attachments between Steiner nerves]
\label{cor:pcpd-loop-free-attachment}
Let $m\geq0$ and let
\[
  B=A\amalg_{\partial c_m}c_m
\]
be a pushout in $\StrCat_\omega$.
Suppose that $A$ and $B$ are isomorphic to Steiner nerves of augmented directed complexes with finite loop-free unital bases.
Let $\Cat_\omega^{\mathrm{inc}}\hookrightarrow\PSh(\Theta)$ be the localization at the spine inclusions \cite[{Definition~1.10}]{Cam23b}, and let $N\colon\StrCat_\omega\to\Cat_\omega^{\mathrm{inc}}$ be the discrete nerve $N(C)(\theta)=\Hom_{\StrCat_\omega}(\theta,C)$ \cite[{Definition~1.12}]{Cam23b}.
Then the comparison map
\[
  N(A)\mathop{\amalg}_{N(\partial c_m)}N(c_m)
  \longrightarrow N(B)
\]
is an equivalence in $\Cat_\omega^{\mathrm{inc}}$.
\end{corollary}
\begin{proof}[prf:pcpd-loop-free-attachment]
\emph{Step~1: linearization adjoins one generator.}
Put $\Lambda_A:=\lambda A$ and $\Lambda_B:=\lambda B$.
The left adjoint $\lambda$ preserves colimits (\lk{notation.4.3.23}{Notation\nobreakspace 4.3.23\null }).
Steiner's equivalence identifies $A$ with $\nu\Lambda_A$ and $B$ with $\nu\Lambda_B$ (\lk{proposition.A.8.3}{Proposition\nobreakspace A.8.3\null }).

Use the globe complex $G[m]\cong\lambda(c_m)$ of \lk{section*.395}{Proposition\nobreakspace 4.3.25\null \nobreakspace\textup{{\textup  {(i)}}\null }}.
For $m\geq1$ and every augmented directed complex $\Lambda$, a map $G[m]_{<m}\to\Lambda$ is a parallel pair of $(m-1)$-cells of $\nu\Lambda$ (\lk{proposition.4.3.24}{Proposition\nobreakspace 4.3.24\null }).
Such a pair is a map $\partial c_m\to\nu\Lambda$.
Hence adjunction identifies $\lambda(\partial c_m)\to\lambda(c_m)$ with the inclusion
\[
  G[m]_{<m}\hookrightarrow G[m].
\]
For $m=0$, its source is $0$.

Thus $\Lambda_B$ is obtained from $\Lambda_A$ by adjoining one positive generator $b$ of degree $m$.
The basis elements are the minimal nonzero positive elements (\lk{section*.3106}{Proposition\nobreakspace A.8.2\null \nobreakspace\textup{{\textup  {(i)}}\null }}).
Hence $\Lambda_A$ is the subcomplex of $\Lambda_B$ on all basis elements except $b$.
Naturality of the unit identifies $A\to B$ with $\nu\Lambda_A\to\nu\Lambda_B$.
The map $c_m\to B$ represents an $m$-cell $g$ with top chain $b$.

\emph{Step~2: the new cell is the atom $\langle b\rangle$.}
For $m=0$, both $g$ and $\langle b\rangle$ have the single row $(b,b)$.
Assume $m\geq1$.
Discarding cells of dimension greater than $m$ preserves pushouts.
Hence $\langle b\rangle$ is a composite of copies of $g$ and images of $m$-cells of $A$.

Top chains add under composition.
Every $m$-cell of $A$ has coefficient $0$ at $b$.
Hence $g$ occurs exactly once.
Every other factor has top chain $0$.

We induct on the number of factors.
A single factor must be $g$.
Otherwise, in the outermost composition one factor $w$ has top chain $0$.
Let $r<m$ be the largest degree in which $w$ has a nonzero row.
Then $w$ is an identity on an $r$-cell with $w_r^-=w_r^+\neq0$.
Let $i$ be the dimension of the composition.
\begin{enumerate}[label=\textup{(\alph*)}]
  \item
    If $i<r$, both rows of $\langle b\rangle$ in degree $r$ dominate $w_r^-=w_r^+$.
    This contradicts
    \[
      \langle b\rangle_r^-\wedge\langle b\rangle_r^+=0
    \]
    (\lk{section*.3107}{Proposition\nobreakspace A.8.2\null \nobreakspace\textup{{\textup  {(ii)}}\null }}).
  \item
    If $i\geq r$, the factor $w$ is a unit for the composition.
    Removing it reduces the number of factors.
\end{enumerate}
Thus $\langle b\rangle=g$.

\emph{Step~3: the attachment is a pushout in $\Seg(\Theta_n)$.}
Let $n$ be the largest degree of a basis element of $\Lambda_B$.
For $m\leq k\leq n$, we prove by induction on $k$ that the comparison
\[
  N_{\Theta_n}(A_{\leq k})
  \mathop{\amalg}_{N_{\Theta_n}(\partial c_m)}
  N_{\Theta_n}(c_m)
  \longrightarrow N_{\Theta_n}(B_{\leq k})
\]
is an equivalence in $\Seg(\Theta_n)$.

For $k\geq1$, the skeletal pushouts attach the $k$-atoms to the $(k-1)$-skeleta (\lk{section*.609}{Theorem\nobreakspace 6.4.5\null \nobreakspace\textup{{\textup  {(ii)}}\null }}, \lk{section*.539}{Lemma\nobreakspace 6.1.9\null \nobreakspace\textup{{\textup  {(i)}}\null }}).
The inclusion $\Lambda_A\subseteq\Lambda_B$ preserves the differentials of the old basis elements.
Hence it preserves their atoms and attaching maps.
Every object of $\Theta_n$ is nonempty and connected.
Consequently $N_{\Theta_n}$ preserves coproducts of globes.

\begin{enumerate}[label=\textup{(\alph*)}]
  \item
    Suppose $k=m=0$.
    Then $N_{\Theta_n}(\partial c_0)=\varnothing$.
    Both sides are the nerve of the set of $0$-generators of $A$ with $b$ adjoined.
  \item
    Suppose $k=m\geq1$.
    The $(m-1)$-skeleta agree.
    The sole additional $m$-atom of $B$ is $\langle b\rangle$.
    Splitting off its globe gives the required pushout.
  \item
    Suppose $k>m$.
    The $k$-atoms and their attaching maps agree under the inclusion.
    Commuting the skeletal pushouts gives the claim by induction at $k-1$.
\end{enumerate}
Take $k=n$.

\emph{Step~4: the attachment is a pushout in $\Cat_\omega^{\mathrm{inc}}$.}
Let $j_n\colon\Theta_n\hookrightarrow\Theta$ be the inclusion.
It has a left adjoint $t_n$, given by
\[
  t_0(\theta)=c_0,
  \qquad
  t_n([p];\theta_1,\ldots,\theta_p)=([p];t_{n-1}\theta_1,\ldots,t_{n-1}\theta_p).
\]
Indeed, for every strict $n$-category $C$, a functor $([p];\theta_1,\ldots,\theta_p)\to C$ consists of objects $x_0,\ldots,x_p$ and functors $\theta_i\to\Hom_C(x_{i-1},x_i)$ to strict $(n-1)$-categories.
Induction on $n$ gives natural bijections $\Hom(\theta,C)\cong\Hom(t_n\theta,C)$.
For $n=0$, they hold because $\theta$ is nonempty and connected.

Hence $t_n^*\colon\PSh(\Theta_n)\to\PSh(\Theta)$ is left Kan extension along $j_n$.
It preserves colimits and sends $\yo(\theta)$ to $\yo(j_n\theta)$ for every $\theta\in\Theta_n$.
It therefore sends the binary-partition maps of \lk{definition.5.3.1}{Definition\nobreakspace 5.3.1\null } to basic wedge inclusions of $\Theta$, for which the objects of $\Cat_\omega^{\mathrm{inc}}$ are local \cite[{Lemma~1.9}]{Cam23b}.
Thus $t_n^*$ followed by the localization induces a colimit-preserving functor $\Seg(\Theta_n)\to\Cat_\omega^{\mathrm{inc}}$.

The four corners are gaunt strict $n$-categories, since $m\leq n$.
Their $\Theta_n$-nerves are discrete (\lk{proposition.A.3.18}{Proposition\nobreakspace A.3.18\null }).
For every such $C$, the bijections above give $t_n^*N_{\Theta_n}(C)\cong N(C)$, which is already local.
Applying the induced functor to the pushout of Step~3 at $k=n$ proves the claim.
\end{proof}

\section{Anchoring}\label{sec:pcpd-anchoring}

A floating component of the incidence graph of a molecule is a cluster of top generators attached neither to its source nor to its target.
Source-positive and target-positive molecules, among them all $1$-molecules, have none (\lk{proposition.6.5.5}{Proposition\nobreakspace 6.5.5\null }).

In a pasting-labellable $2$-molecule, a floating component would become a $2$-scalar of positive degree after identification of the vertices, that is, a nonempty sequence of rewrites from the empty word to itself.
Before the identification, every $2$-scalar of the component is an identity (\lk{proposition.6.1.23}{Proposition\nobreakspace 6.1.23\null }), so every word created from an empty word is nonempty.
By \lk{lemma.6.5.4}{Lemma\nobreakspace 6.5.4\null }, rewriting such words never returns to the empty word, and therefore pasting-labellable $2$-molecules are anchored (\lk{proposition.6.5.5}{Proposition\nobreakspace 6.5.5\null }).

In dimension three, a floating component need not come from a scalar cell of the molecule (\lk{example.6.5.7}{Example\nobreakspace 6.5.7\null }), and whether pasting-labellable molecules of dimension at least three are anchored is open (\lk{question.6.5.8}{Question\nobreakspace 6.5.8\null }).

\begin{definition}[Anchored molecules]
\label{def:pcpd-anchored-positive}
Let $m\geq1$, let $P\in\Mol_m$, and let $\operatorname{Inc}(P)$ be the incidence graph of \lk{definition.3.4.6}{Definition\nobreakspace 3.4.6\null }, with vertex set $\Gen_m(P)\amalg\{-,+\}$ and edge set $\Gen_{m-1}(P)$ (\lk{section*.321}{Theorem\nobreakspace 3.4.7\null \nobreakspace\textup{{\textup  {(i)}}\null }}, \lk{section*.322}{Theorem\nobreakspace 3.4.7\null \nobreakspace\textup{{\textup  {(ii)}}\null }}).
A connected component of the underlying undirected graph of $\operatorname{Inc}(P)$ is \emph{anchored} if it contains $-$ or $+$, and \emph{floating} otherwise.
We call $P$ \emph{anchored} if every connected component of $\operatorname{Inc}(P)$ is anchored.
\end{definition}

\begin{definition}[Source-positive and target-positive molecules]
\label{def:pcpd-positive-molecules}
Let $m\geq1$, let $P\in\Mol_m$, and use the input and output generator loci $\operatorname{In}(e),\operatorname{Out}(e)\subseteq\Gen_{m-1}(P)$ of \lk{definition.3.4.6}{Definition\nobreakspace 3.4.6\null }.
We call $P$ \emph{source-positive} if $\operatorname{In}(e)\neq\varnothing$ for every $e\in\Gen_m(P)$, and \emph{target-positive} if $\operatorname{Out}(e)\neq\varnothing$ for every $e\in\Gen_m(P)$.
We call $P$ \emph{hereditarily source-positive} (respectively \emph{hereditarily target-positive}) if $P$ and every iterated face $\partial_i^\epsilon P$ ($1\leq i<m$, $\epsilon\in\{-,+\}$) are source-positive (respectively target-positive).
\end{definition}

\begin{hypothesis}[Creatable-word rewrite system]
\label{hyp:pcpd-creatable-words}
Let $Z$ and $A$ be sets with endpoint maps $s_Z,t_Z\colon A\to Z$, and let $A^*$ be the free monoid on $A$ with empty word $1$.
Call a nonempty word $a_1\cdots a_m\in A^*$ \emph{$Z$-composable} from $s_Z(a_1)$ to $t_Z(a_m)$ if $t_Z(a_i)=s_Z(a_{i+1})$ for every $1\leq i<m$.
Let $\cR$ be a set of rewrite rules $(u\Rightarrow v)$ where each rule has one of two forms:
\begin{itemize}
  \item $u$ is a nonempty $Z$-composable word, and $v$ is either a nonempty $Z$-composable word with the same $Z$-endpoints as $u$, or a vertex-labelled empty target $1_z$ when $s_Z(u)=t_Z(u)=z$;
  \item $u$ is a vertex-labelled empty source $1_z$ ($z\in Z$), and $v$ is a nonempty $Z$-composable loop from $z$ to $z$.
\end{itemize}
Interpret every vertex-labelled empty word $1_z$ (whether source or target) as the empty word $1$ in $A^*$.
Let $\cU\subseteq A^*$ be a set of nonempty $Z$-composable loops (so each $u\in\cU$ has a unique endpoint $s_Z(u)=t_Z(u)\in Z$) satisfying:
\begin{enumerate}[label=\textup{(\arabic*)}]
  \item\ilb{item:pcpd-creatable-words-creation}
    for every rule $(1_z\Rightarrow v)\in\cR$, we have $v\in\cU$;
  \item\ilb{item:pcpd-creatable-words-closure}
    whenever $w=x\,u\,y\in\cU$ ($x,y\in A^*$) and $(u\Rightarrow v)\in\cR$ has $u$ nonempty (including when $v=1_z$, interpreted as $1\in A^*$), we have $x\,v\,y\in\cU$; and whenever $w_1,w_2\in A^*$ satisfy $w_1w_2\in\cU$ and $v\in\cU$ satisfies either $w_1=w'_1a$ ($w'_1\in A^*$, $a\in A$, $t_Z(a)=s_Z(v)$) or $w_2=bw'_2$ ($w'_2\in A^*$, $b\in A$, $s_Z(b)=s_Z(v)$), we have $w_1vw_2\in\cU$.
\end{enumerate}
\end{hypothesis}

\begin{lemma}[Insertion closure of creatable words under rewriting]
\label{lem:pcpd-creatable-words}
Under \lk{hypothesis.6.5.3}{Hypothesis\nobreakspace 6.5.3\null }, define $\cL_1:=\cU$, recursively set
\[
  \cL_k:=\bigl\{w_1vw_2:\,v\in\cU,\;w_1,w_2\in A^*,\;w_1w_2\in\cL_{k-1}\bigr\}
  \qquad(k\geq2),
\]
and put $\cL:=\bigcup_{k\geq1}\cL_k$.
Then:
\begin{enumerate}[label=\textup{(\roman*)}]
  \item\ilb{item:pcpd-creatable-words-insertions}
    for every $k\geq1$, whenever $w_1,w_2\in A^*$ satisfy $w_1w_2\in\cL_k$ and $v\in\cU$ satisfies either $w_1=w'_1a$ ($w'_1\in A^*$, $a\in A$, $t_Z(a)=s_Z(v)$) or $w_2=bw'_2$ ($w'_2\in A^*$, $b\in A$, $s_Z(b)=s_Z(v)$), we have $w_1vw_2\in\cL_k$;
  \item\ilb{item:pcpd-creatable-words-rewriting}
    for every $w=x\,u\,y\in\cL$ ($x,y\in A^*$) and every rule $(u\Rightarrow v)\in\cR$ (interpreting every $1_z$ as $1$ in $A^*$), we have $x\,v\,y\in\cL$; in particular, no rewrite sequence starting in $\cU$ reaches $1$.
\end{enumerate}
\end{lemma}
\begin{proof}[prf:pcpd-creatable-words]
Every word in $\cU$ is nonempty, so by induction every word in $\cL$ is nonempty and $1\notin\cL$.

\emph{Assertion~\lk{section*.614}{\textup{{\textup  {(i)}}\null }}.}
We induct on $k\geq1$, the base case $k=1$ being \lk{section*.613}{Hypothesis\nobreakspace 6.5.3\null \nobreakspace\textup{{\textup  {(2)}}\null }}.
For $k\geq2$, write $w_1w_2=xuy$ with $u\in\cU$, $x,y\in A^*$, and $xy\in\cL_{k-1}$.
Because $u$ is nonempty, the factorization $w_1w_2=xuy$ falls into one of three cases according to the position of the cut between $w_1$ and $w_2$:
\begin{enumerate}[label=\textup{(\alph*)}]
  \item $w_1=xu_1$ and $w_2=u_2y$ with $u=u_1u_2$, where either $w_1=w'_1a$ with $u_1=u'_1a$ ($u'_1\in A^*$) or $w_2=bw'_2$ with $u_2=bu'_2$ ($u'_2\in A^*$).
    Applying the $k=1$ case to $u_1u_2=u\in\cU$ gives $u':=u_1vu_2\in\cU$, and hence $w_1vw_2=xu'y\in\cL_k$.
  \item $x=w_1x_2$ and $w_2=x_2uy$, where either $w_1=w'_1a$ or $w_2=bw'_2$ with $x_2=bx'_2$ ($x'_2\in A^*$).
    Then $w_1(x_2y)=xy\in\cL_{k-1}$ matches $v$ at the cut between $w_1$ and $x_2y$, so the induction hypothesis gives $(w_1vx_2)y\in\cL_{k-1}$, and inserting $u\in\cU$ gives $w_1vw_2=(w_1vx_2)uy\in\cL_k$.
  \item $y=y_1w_2$ and $w_1=xuy_1$, where either $w_2=bw'_2$ or $w_1=w'_1a$ with $y_1=y'_1a$ ($y'_1\in A^*$).
    Then $(xy_1)w_2=xy\in\cL_{k-1}$ matches $v$ at the cut between $xy_1$ and $w_2$, so the induction hypothesis gives $x(y_1vw_2)\in\cL_{k-1}$, and inserting $u\in\cU$ gives $w_1vw_2=xu(y_1vw_2)\in\cL_k$.
\end{enumerate}

\emph{Assertion~\lk{section*.615}{\textup{{\textup  {(ii)}}\null }}.}
Let $w=x\,u\,y\in\cL$ rewrite to $w'=x\,v\,y$ via $(u\Rightarrow v)\in\cR$.
We show $w'\in\cL$ by induction on the least $k\geq1$ with $w\in\cL_k$:
\begin{enumerate}[label=\textup{(\alph*)}]
  \item If $u=1_z$, then $v\in\cU$ by \lk{section*.612}{Hypothesis\nobreakspace 6.5.3\null \nobreakspace\textup{{\textup  {(1)}}\null }}, so $w'=x\,v\,y\in\cL_{k+1}\subseteq\cL$.
  \item If $u$ is nonempty and $k=1$, then $w=x\,u\,y\in\cU$, so \lk{section*.613}{Hypothesis\nobreakspace 6.5.3\null \nobreakspace\textup{{\textup  {(2)}}\null }} gives $w'=x\,v\,y\in\cU=\cL_1\subseteq\cL$ (hence $w'$ is nonempty even when $v=1_z$ is interpreted as $1\in A^*$).
  \item If $u$ is nonempty and $k\geq2$, write $w=w_1v_0w_2$ with $v_0\in\cU$, $w_1,w_2\in A^*$, and $w_1w_2\in\cL_{k-1}$.
    Because $u$ is nonempty and $Z$-composable, it cannot straddle either endpoint of $v_0$: otherwise $Z$-composability of $u$ would match $s_Z(v_0)$ or $t_Z(v_0)$ to the adjacent letter of $w_1$ or $w_2$, so \lk{section*.614}{\textup{{\textup  {(i)}}\null }} would give $w\in\cL_{k-1}$, contradicting minimality of $k$.
    Hence $u$ is a subword of $v_0$, of $w_1$, or of $w_2$.
    If $u$ is a subword of $v_0$, then case~\textup{(b)} replaces $v_0$ by $v'_0\in\cU$ (which remains nonempty even when $v=1_z$ is interpreted as $1\in A^*$), giving $w'=w_1v'_0w_2\in\cL_k\subseteq\cL$.
    If $u$ is a subword of $w_1$ or $w_2$, then rewriting the corresponding factor of $w_1w_2\in\cL_{k-1}$ lands in $\cL$ by the induction hypothesis on $k-1$ (even when $v=1_z$), and re-inserting $v_0\in\cU$ gives $w'\in\cL$.
\end{enumerate}
Since $1\notin\cL$, no rewrite sequence starting in $\cU\subseteq\cL$ can reach $1$.
\end{proof}

\begin{proposition}[Anchoring of positive and two-dimensional molecules]
\label{prop:pcpd-anchoring}
Let $m\geq1$ and let $P\in\Mol_m$.
\begin{enumerate}[label=\textup{(\roman*)}]
  \item\ilb{item:pcpd-anchoring-source-target-positivity-implies}
    If $P$ is source-positive or target-positive (\lk{definition.6.5.2}{Definition\nobreakspace 6.5.2\null }), then $P$ is anchored (\lk{definition.6.5.1}{Definition\nobreakspace 6.5.1\null }).
  \item\ilb{item:pcpd-anchoring-low-dimensional-pasting-labellable-molecules-anchored}
    If $m\in\{1,2\}$ and $P$ is pasting-labellable (\lk{definition.6.3.1}{Definition\nobreakspace 6.3.1\null }), then $P$ is anchored.
\end{enumerate}
\end{proposition}
\begin{proof}[prf:pcpd-anchoring]
\emph{Assertion~\lk{section*.617}{\textup{{\textup  {(i)}}\null }}.}
Source- or target-positivity rules out a floating component of top generators by \lk{proposition.3.4.9}{Proposition\nobreakspace 3.4.9\null }.
Every component of $\operatorname{Inc}(P)$ missing both $-$ and $+$ would be floating, so $P$ is anchored.

\emph{Assertion~\lk{section*.618}{\textup{{\textup  {(ii)}}\null }}.}
For $m=1$, every $1$-molecule $[k]$ ($k\geq0$, \lk{corollary.3.3.21}{Corollary\nobreakspace 3.3.21\null }) is source-positive because $\Gen_0(\partial_0^-c_1)=\{-\}\neq\varnothing$, hence anchored by \lk{section*.617}{\textup{{\textup  {(i)}}\null }}.

Now let $P\in\Mol_2$ be pasting-labellable, and suppose for contradiction that $\operatorname{Inc}(P)$ (\lk{definition.3.4.6}{Definition\nobreakspace 3.4.6\null }) has a floating component $(C,A_C)$ with $C\subseteq\Gen_2(P)$ ($C\neq\varnothing$) and $A_C\subseteq\Gen_1(P)$.
Let $\eta\colon\Gen P\to K:=\tau_{\leq0}^{\Cpd_2}\Gen P$ be the pasting shadow of $P$ (\lk{lemma.6.3.4}{Lemma\nobreakspace 6.3.4\null } with $\Gamma=\{1\}$).
Put $Z:=\Gen_0(K)\simeq\pi_0\Gen_0(P)$, $C':=\Gen_2(P)\setminus C$, and $A':=\Gen_1(P)\setminus A_C$, and write $\mathrm{src}(u):=u\sigma_1^-$ and $\mathrm{tgt}(u):=u\sigma_1^+$ for the $1$-faces of every $2$-cell $u$.

\emph{Step~1: the component computad $K_C$ is pasting and its $1$-faces separate.}
By \lk{lemma.6.3.4}{Lemma\nobreakspace 6.3.4\null } and \lk{section*.321}{Theorem\nobreakspace 3.4.7\null \nobreakspace\textup{{\textup  {(i)}}\null }}, $K\in\Cpd_2^{\mathrm{paste}}$ has finite discrete generator sets $Z$, $\Gen_1(K)\simeq A_C\amalg A'$, and $\Gen_2(K)\simeq C\amalg C'$.
Let $\Gen_1(K)\simeq A\amalg A''$ be either of the splittings $(A_C,A')$ and $(A',A_C)$.
By \lk{corollary.6.1.14}{Corollary\nobreakspace 6.1.14\null }, the discrete $1$-computad $(Z,A,\partial_1|_A)$ is pasting, with a map to $K_{\leq1}$ (\lk{lemma.6.1.7}{Lemma\nobreakspace 6.1.7\null }) and $\Free(Z,A,\partial_1|_A)\simeq\Free_{\Pol_1}(Z,A)$ (\lk{section*.549}{Theorem\nobreakspace 6.1.12\null \nobreakspace\textup{{\textup  {(ii)}}\null }}).
Since $\Free K_{\leq1}=Z[\partial_1]$ (\lk{definition.2.1.2}{Definition\nobreakspace 2.1.2\null }), the functor $\deg_{A''}\colon\Free K_{\leq1}\to\Bdeloop{1}\N$ of \lk{lemma.2.4.14}{Lemma\nobreakspace 2.4.14\null } with weight $1$ on $A''$ and $0$ on $A$ exists.
On $Z$ its value is the only point of $\Map(c_0,\Bdeloop{1}\N)\simeq\ast$, and on $\Gen_1(K)$ the components of value $0$ are $A$ (\lk{section*.213}{Lemma\nobreakspace 2.6.15\null \nobreakspace\textup{{\textup  {(i)}}\null }}, \lk{section*.214}{Lemma\nobreakspace 2.6.15\null \nobreakspace\textup{{\textup  {(ii)}}\null }}).
Hence \lk{lemma.2.6.17}{Lemma\nobreakspace 2.6.17\null }, with $n=1$ and a single coordinate with $d=1$, applied to this map and evaluated at $c_1$ using $\Map(c_1,\Bdeloop{1}\N)\simeq\N$, identifies the $1$-cells of $\Free_{\Pol_1}(Z,A)$ with the $1$-cells of $\Free K_{\leq1}$ of $A''$-degree~$0$.
Because $(C,A_C)$ is a connected component of $\operatorname{Inc}(P)$, every $e\in C$ satisfies $\operatorname{In}(e)\cup\operatorname{Out}(e)\subseteq A_C$ and every $e'\in C'$ satisfies $\operatorname{In}(e')\cup\operatorname{Out}(e')\subseteq A'$ (\lk{section*.322}{Theorem\nobreakspace 3.4.7\null \nobreakspace\textup{{\textup  {(ii)}}\null }}).
By \lk{lemma.3.4.3}{Lemma\nobreakspace 3.4.3\null } and \lk{section*.186}{Lemma\nobreakspace 2.4.16\null \nobreakspace\textup{{\textup  {(iii)}}\null }}, under $\Free\eta$ the $1$-faces of every $e\in C$ have $A'$-degree~$0$ and hence lie in $\Free_{\Pol_1}(Z,A_C)$, while the $1$-faces of every $e'\in C'$ have $A_C$-degree~$0$ and hence lie in $\Free_{\Pol_1}(Z,A')$.
Therefore $K_C:=((Z,A_C,\partial_1|_{A_C}),C,\partial_2|_C)$ is a discrete $2$-computad equipped with a morphism $K_C\to K$ in $\Cpd_2$ (\lk{lemma.6.1.7}{Lemma\nobreakspace 6.1.7\null }), so $K_C\in\Cpd_2^{\mathrm{paste}}$ by \lk{section*.556}{Proposition\nobreakspace 6.1.17\null \nobreakspace\textup{{\textup  {(iii)}}\null }}$\Rightarrow$\lk{section*.554}{\textup{{\textup  {(i)}}\null }}.

\emph{Step~2: collapsing $Z$ produces a positive-degree $2$-scalar $\bar w$ in $\overline{\mathcal G}_C$.}
By \lk{section*.549}{Theorem\nobreakspace 6.1.12\null \nobreakspace\textup{{\textup  {(ii)}}\null }}, we have strict $2$-categories $\mathcal G:=\Free K\simeq\Free_{\Pol_2}(K^{\mathrm{str}})$ and $\mathcal G_C:=\Free K_C\simeq\Free_{\Pol_2}(K_C^{\mathrm{str}})$.
Collapsing $Z$ to a single object $\ast$ yields the strict $2$-category $\overline{\mathcal G}_C:=\Free_{\Pol_2}(\{\ast\},A_C,C)$ (\lk{definition.6.1.2}{Definition\nobreakspace 6.1.2\null }), whose underlying $1$-category is the free monoid $A_C^*$ with empty word $1_\ast$ and concatenation $uv$ matching $v\circ_0u$.
By Step~1, every $e'\in C'$ has $\mathrm{src}(e'),\mathrm{tgt}(e')\in\Free_{\Pol_1}(Z,A')$.
Hence the pushout property of \lk{definition.6.1.2}{Definition\nobreakspace 6.1.2\null } defines a strict $2$-functor $\kappa\colon\mathcal G\to\overline{\mathcal G}_C$ collapsing $Z$ to $\{\ast\}$ and sending $A'\mapsto1_\ast$, $C'\mapsto1^2_\ast$, and $(A_C,C)\mapsto(A_C,C)$.
These morphisms assemble into the diagrams
\[
  \dg{72}{149.6553pt}{11.38043pt}{5.15965pt}
  \qquad
  \dg{73}{114.36911pt}{25.7082pt}{25.7082pt}
\]
Let $w:=(\Free\eta)(p_P)$ be the image of the mark $p_P\colon c_2\actto P$ in $\mathcal G$.
Because $(C,A_C)$ is floating, we have $\operatorname{In}(P)\cup\operatorname{Out}(P)\subseteq A'$ (\lk{definition.3.4.6}{Definition\nobreakspace 3.4.6\null }), so $\mathrm{src}(w)$ and $\mathrm{tgt}(w)$ have $A_C$-degree~$0$ in $\Free_{\Pol_1}(Z,A_C\amalg A')$ (\lk{lemma.3.4.3}{Lemma\nobreakspace 3.4.3\null }, \lk{section*.186}{Lemma\nobreakspace 2.4.16\null \nobreakspace\textup{{\textup  {(iii)}}\null }}) and hence lie in $\Free_{\Pol_1}(Z,A')$.
Therefore $\bar w:=\kappa(w)\colon1_\ast\Rightarrow1_\ast$ in $\overline{\mathcal G}_C$.
Since $\deg_2^{\mathrm{str}}\circ\kappa=\deg_C^{\mathrm{str}}$ on $\mathcal G$ (\lk{section*.532}{Lemma\nobreakspace 6.1.3\null \nobreakspace\textup{{\textup  {(iii)}}\null }}) and $\deg_e^{\mathrm{str}}(w)=\deg_e(w)=1$ for every $e\in C\amalg C'$ (\lk{lemma.6.1.13}{Lemma\nobreakspace 6.1.13\null }, \lk{section*.590}{Lemma\nobreakspace 6.3.4\null \nobreakspace\textup{{\textup  {(ii)}}\null }}), we obtain $\ell:=\deg_2^{\mathrm{str}}(\bar w)=\deg_C^{\mathrm{str}}(w)=\#C>0$.

\emph{Step~3: ruling out the rewrite sequence via creatable words.}
By middle-four interchange in $\overline{\mathcal G}_C$, $\bar w$ factors as a vertical composite of $\ell$ whiskered generators $e_1,\ldots,e_\ell\in C$, yielding a rewrite sequence in $A_C^*$,
\[
  1_\ast=p_0\Longrightarrow p_1\Longrightarrow\cdots\Longrightarrow p_\ell=1_\ast,
\]
in which each step $p_{i-1}\Rightarrow p_i$ replaces a subword $\mathrm{src}(e_i)$ by $\mathrm{tgt}(e_i)$.
Write $s_Z,t_Z\colon A_C\to Z$ for the endpoint maps in $K_C$, and let $\cR:=\{(\mathrm{src}(e)\Rightarrow\mathrm{tgt}(e)):e\in C\}$.
Let $\cU\subseteq A_C^*$ be the set of words $u\in A_C^*$ for which there exists $z\in Z$ such that $u$ represents a $1$-cell $z\to z$ in $\Free_{\Pol_1}(Z,A_C)$ admitting a positive-degree $2$-cell $1_z\Rightarrow u$ in $\mathcal G_C$.
Because $K_C\in\Cpd_2^{\mathrm{paste}}$, $\mathcal G_C$ has no non-identity $2$-scalars (\lk{proposition.6.1.23}{Proposition\nobreakspace 6.1.23\null }), so every $u\in\cU$ is nonempty and no $e\in C$ has $\mathrm{src}(e)=\mathrm{tgt}(e)=1_z$; hence every rule in $\cR$ satisfies the rule-form requirement of \lk{hypothesis.6.5.3}{Hypothesis\nobreakspace 6.5.3\null }.
Every $e\in C$ with $\mathrm{src}(e)=1_z$ has degree~$1$ in $\mathcal G_C$ and nonempty target $\mathrm{tgt}(e)$, so $\mathrm{tgt}(e)\in\cU$, verifying \lk{section*.612}{Hypothesis\nobreakspace 6.5.3\null \nobreakspace\textup{{\textup  {(1)}}\null }}.
Whiskering every $e\in C$ with nonempty $\mathrm{src}(e)$ (including the case $\mathrm{tgt}(e)=1_z$ for some $z\in Z$) into a positive-degree $2$-cell $1_{z_0}\Rightarrow x\,\mathrm{src}(e)\,y$ in $\mathcal G_C$ produces a positive-degree $2$-cell $1_{z_0}\Rightarrow x\,\mathrm{tgt}(e)\,y$, whose target (interpreting $1_z$ as $1$ in $A_C^*$) is nonempty by \lk{proposition.6.1.23}{Proposition\nobreakspace 6.1.23\null } and therefore belongs to $\cU$; similarly, whiskering a positive-degree $2$-cell $1_z\Rightarrow v$ ($v\in\cU$) into a $Z$-matched cut of $1_{z_0}\Rightarrow w_1w_2$ ($w_1w_2\in\cU$) produces a positive-degree $2$-cell $1_{z_0}\Rightarrow w_1vw_2$ in $\mathcal G_C$, placing $w_1vw_2\in\cU$.
This verifies \lk{section*.613}{Hypothesis\nobreakspace 6.5.3\null \nobreakspace\textup{{\textup  {(2)}}\null }}.
At the first step $p_0=1_\ast\Rightarrow p_1$, we have $\mathrm{src}(e_1)=1_\ast$ and hence $p_1=\mathrm{tgt}(e_1)\in\cU$.
Thus $p_1\Rightarrow\cdots\Rightarrow p_\ell=1_\ast$ contradicts \lk{section*.615}{Lemma\nobreakspace 6.5.4\null \nobreakspace\textup{{\textup  {(ii)}}\null }}.
\end{proof}

\begin{definition}[A $3$-molecule with a floating component]
\label{def:pcpd-floating-obstruction}
Let $X_{\mathrm{fl}}\in\Pol_3$ be the finite strict $3$-polygraph (\lk{definition.6.1.2}{Definition\nobreakspace 6.1.2\null }) with:
\begin{enumerate}[label=\textup{(\arabic*)}]
  \item\ilb{item:pcpd-floating-obstruction-generators-dimension-two}
    $E_0(X_{\mathrm{fl}})=\{0,1,2\}$, $E_1(X_{\mathrm{fl}})=\{p,q\colon0\to1,\;f\colon1\to2\}$, $E_2(X_{\mathrm{fl}})=\{\alpha\colon p\Rightarrow q,\;a\colon f\Rightarrow f\}$;
  \item\ilb{item:pcpd-floating-obstruction-two-top-dimensional-generators}
    $E_3(X_{\mathrm{fl}})=\{e_1\colon1_{f\circ_0p}\Rrightarrow a\circ_01_p,\;e_2\colon a\circ_01_q\Rrightarrow1_{f\circ_0q}\}$.
\end{enumerate}
Let $A_\alpha,A_a\in\Mol_2$ be copies of $c_2=\At([1],[1])$ labelled by the cells $\alpha$ and $a$ of $\Free_{\Pol_3}(X_{\mathrm{fl}})$, and write $p,q,f$ also for copies of $c_1$ with these labels.
Write $f_-,f_+$ for the source and target edges of $A_a$, which are both labelled $f$.
By \lk{section*.309}{Lemma\nobreakspace 3.4.1\null \nobreakspace\textup{{\textup  {(i)}}\null }}, \lk{section*.310}{Lemma\nobreakspace 3.4.1\null \nobreakspace\textup{{\textup  {(ii)}}\null }}, and \lk{section*.312}{Lemma\nobreakspace 3.4.1\null \nobreakspace\textup{{\textup  {(iii)}}\null }\nobreakspace\textup{{\textup  {(a)}}\null }}, the pairs $(\walkingid^*(f\circ_0p),A_a\circ_0\walkingid^*(p))$ and $(A_a\circ_0\walkingid^*(q),\walkingid^*(f\circ_0q))$ have matching $1$-boundaries $f\circ_0p$ and $f\circ_0q$, respectively, so they define $3$-profiles (\lk{definition.3.1.1}{Definition\nobreakspace 3.1.1\null }, \lk{section*.276}{Theorem\nobreakspace 3.2.3\null \nobreakspace\textup{{\textup  {(ii)}}\null }}) and $3$-atoms in $\Mol_3$:
\[
  A_{e_1}:=\At\bigl(\walkingid^*(f\circ_0p),\,A_a\circ_0\walkingid^*(p)\bigr),
  \qquad
  A_{e_2}:=\At\bigl(A_a\circ_0\walkingid^*(q),\,\walkingid^*(f\circ_0q)\bigr).
\]
Form the $1$-composites
\[
  T_1:=\walkingid^*\bigl(\walkingid^*(f)\circ_0A_\alpha\bigr)\circ_1 A_{e_1},
  \qquad
  T_2:=A_{e_2}\circ_1\walkingid^*\bigl(\walkingid^*(f)\circ_0A_\alpha\bigr),
\]
whose middle $2$-faces $\partial_2^+T_1$ and $\partial_2^-T_2$ are both the globular sum $A_a\circ_0A_\alpha$ (\lk{section*.312}{Lemma\nobreakspace 3.4.1\null \nobreakspace\textup{{\textup  {(iii)}}\null }\nobreakspace\textup{{\textup  {(a)}}\null }}, \lk{section*.277}{Theorem\nobreakspace 3.2.3\null \nobreakspace\textup{{\textup  {(iii)}}\null }}, \lk{section*.50}{Proposition\nobreakspace 1.1.21\null \nobreakspace\textup{{\textup  {(i)}}\null }}), with the marks
\[
  (1_{f_+}\circ_0\alpha)\circ_1(a\circ_01_p)
  =a\circ_0\alpha
  =(a\circ_01_q)\circ_1(1_{f_-}\circ_0\alpha).
\]
Define $T_{\mathrm{fl}}:=T_2\circ_2T_1\in\Mol_3$.
\end{definition}

\begin{example}[A floating $3$-dimensional component without scalar extraction]
\label{ex:pcpd-floating-obstruction}
Let $X_{\mathrm{fl}}\in\Pol_3$ and $T_{\mathrm{fl}}\in\Mol_3$ be the $3$-polygraph and $3$-molecule of \lk{definition.6.5.6}{Definition\nobreakspace 6.5.6\null }.
Then $\operatorname{Inc}(T_{\mathrm{fl}})$ has two connected components: the anchored edge $-\xrightarrow{\alpha}+$ and the floating component $e_1\xrightarrow{a}e_2$.
Moreover, no $3$-cell $x\colon c_3\to T_{\mathrm{fl}}$ whose support uses both $e_1$ and $e_2$ has identity $2$-faces.
\end{example}
\begin{proof}[prf:pcpd-floating-obstruction]
Write $T:=T_{\mathrm{fl}}$ and $D:=\Free_{\Pol_3}(X_{\mathrm{fl}})$.

\emph{Step~1: the incidence graph.}
An atom has one top generator, an identity extension has none, and composition takes the disjoint union of the top generators (\lk{definition.3.3.1}{Definition\nobreakspace 3.3.1\null }, \lk{proposition.3.2.5}{Proposition\nobreakspace 3.2.5\null }, \lk{lemma.3.4.2}{Lemma\nobreakspace 3.4.2\null }), so $\Gen_3(T)=\{e_1,e_2\}$.
By \lk{lemma.3.4.1}{Lemma\nobreakspace 3.4.1\null }, both $2$-faces of $T$ are $\walkingid^*(f)\circ_0A_\alpha$, the source of $A_{e_1}$ and the target of $A_{e_2}$ are identity extensions, and $T_1$ and $T_2$ are glued along $A_a\circ_0A_\alpha$.
In this common face, $A_a$ is the target of $A_{e_1}$ and the source of $A_{e_2}$ up to an identity factor, and $A_\alpha$ belongs to the outer faces on both sides.
Hence, in the notation of \lk{definition.3.4.6}{Definition\nobreakspace 3.4.6\null },
\[
  \operatorname{In}(T)=\operatorname{Out}(T)=\{\alpha\},
  \qquad
  \operatorname{Out}(e_1)=\operatorname{In}(e_2)=\{a\},
  \qquad
  \operatorname{In}(e_1)=\operatorname{Out}(e_2)=\varnothing.
\]
Every $2$-generator of $T$ has a producer and a consumer (\lk{section*.322}{Theorem\nobreakspace 3.4.7\null \nobreakspace\textup{{\textup  {(ii)}}\null }}), so $\alpha$ and $a$ are the only edges of $\operatorname{Inc}(T)$, and its components are $-\xrightarrow{\alpha}+$ and $e_1\xrightarrow{a}e_2$.

\emph{Step~2: a functor $\varphi\colon T\to D$ with $\varphi(e_i)=e_i$.}
The strict $3$-category $D$ is gaunt and hence an object of $\Catn{3}$ (\lk{section*.533}{Lemma\nobreakspace 6.1.3\null \nobreakspace\textup{{\textup  {(iv)}}\null }}, \lk{theorem.A.3.10}{Theorem\nobreakspace A.3.10\null }).
The labels of the globes $A_\alpha$, $A_a$, $p$, $q$, $f$ agree on all faces along which $T$ is glued, and they send the profiles of $A_{e_1}$ and $A_{e_2}$ to the boundaries of $e_1$ and $e_2$ in $D$.
The pushouts that construct $T$ (\lk{section*.276}{Theorem\nobreakspace 3.2.3\null \nobreakspace\textup{{\textup  {(ii)}}\null }}, \lk{definition.3.3.1}{Definition\nobreakspace 3.3.1\null }, \lk{section*.277}{Theorem\nobreakspace 3.2.3\null \nobreakspace\textup{{\textup  {(iii)}}\null }}) therefore give the functor $\varphi$.

\emph{Step~3: top degrees.}
For a generator $b$ of $X_{\mathrm{fl}}$ of dimension $k$, let $d_b$ be the strict degree on the $k$-cells of $D$ with weight $1$ on $b$ and $0$ on the other $k$-generators (\lk{section*.530}{Lemma\nobreakspace 6.1.3\null \nobreakspace\textup{{\textup  {(i)}}\null }}, \lk{section*.532}{Lemma\nobreakspace 6.1.3\null \nobreakspace\textup{{\textup  {(iii)}}\null }}).
The strict $3$-category $\Bdeloop{3}\N$ is the object of \lk{definition.2.3.11}{Definition\nobreakspace 2.3.11\null } (\lk{lemma.2.3.12}{Lemma\nobreakspace 2.3.12\null }, \lk{lemma.6.1.4}{Lemma\nobreakspace 6.1.4\null }, \lk{theorem.A.3.10}{Theorem\nobreakspace A.3.10\null }).
Hence $d_{e_i}\circ\varphi$ is a functor $T\to\Bdeloop{3}\N$ in $\Catn{3}$ with value $1$ on $e_i$ and $0$ on the other top generator, and by uniqueness in \lk{lemma.2.4.14}{Lemma\nobreakspace 2.4.14\null } it induces $\deg_{e_i}$ on $3$-cells.

Let $x\colon c_3\to T$ be a $3$-cell whose support $S$ uses both $e_1$ and $e_2$, and put $\bar x:=\varphi(x)$.
By \lk{section*.186}{Lemma\nobreakspace 2.4.16\null \nobreakspace\textup{{\textup  {(iii)}}\null }} and \lk{lemma.3.4.3}{Lemma\nobreakspace 3.4.3\null }, $d_{e_i}(\bar x)=\deg_{e_i}(x)$ is the number of top generators of $S$ over $e_i$.
Hence $d_{e_1}(\bar x)>0$ and $d_{e_2}(\bar x)>0$.

\emph{Step~4: multiplicities of $p$ and $q$ in $1$-faces.}
For a cell $y$ of $D$ of dimension $2$ or $3$, write $sy$ and $ty$ for its $1$-source and $1$-target.
We show that every such $y$ satisfies
\begin{equation}\label{eq:pcpd-floating-monotone}
  d_p(sy)\geq d_p(ty),
  \qquad
  d_q(sy)\leq d_q(ty),
\end{equation}
and that every $3$-cell $y$ satisfies
\begin{equation}\label{eq:pcpd-floating-top-degree}
  d_{e_1}(y)>0\implies d_p(sy)>0,
  \qquad
  d_{e_2}(y)>0\implies d_q(ty)>0.
\end{equation}
By \lk{section*.531}{Lemma\nobreakspace 6.1.3\null \nobreakspace\textup{{\textup  {(ii)}}\null }}, it suffices to check generators, identities and composites.
\begin{enumerate}[label=\textup{(\arabic*)}]
  \item
    For $2$-cells, \lk{equation.6.4}{Equation\nobreakspace 6.4\null } holds for $\alpha\colon p\Rightarrow q$, for $a\colon f\Rightarrow f$ and for identities.
    It passes to composites, because the two inequalities add under $\circ_0$ and concatenate under $\circ_1$.
    A $3$-cell has the $1$-faces of its $2$-source, so it satisfies \lk{equation.6.4}{Equation\nobreakspace 6.4\null } as well.
  \item
    The generators $e_1$ and $e_2$ satisfy \lk{equation.6.5}{Equation\nobreakspace 6.5\null }, since their $1$-faces are $f\circ_0p$ and $f\circ_0q$, respectively.
    Identity $3$-cells satisfy it because their top degrees vanish.
  \item
    Let $y=v\circ_iu$ be a composite of $3$-cells that satisfy \lk{equation.6.5}{Equation\nobreakspace 6.5\null }.
    If $d_{e_j}(y)>0$, then $d_{e_j}(u)>0$ or $d_{e_j}(v)>0$ by additivity.
    For $i=0$, the multiplicities in $sy$ and in $ty$ are the sums of those for $u$ and $v$.
    For $i=2$, the cells $u$, $v$ and $y$ have the same $1$-faces.
    For $i=1$, we have $sy=su$, $tu=sv$ and $ty=tv$, and \lk{equation.6.4}{Equation\nobreakspace 6.4\null } gives $d_p(su)\geq d_p(sv)$ and $d_q(tv)\geq d_q(tu)$.
    In each case $y$ satisfies \lk{equation.6.5}{Equation\nobreakspace 6.5\null }.
\end{enumerate}

\emph{Step~5: conclusion.}
By Steps~3 and~4, $d_p(s\bar x)>0$ and $d_q(t\bar x)>0$.
No $1$-cell of $D$ contains both $p$ and $q$, because both have source $0$ and no $1$-generator has target $0$.
Hence $s\bar x\neq t\bar x$, so neither $2$-face of $\bar x$ is an identity.
Since $\varphi$ preserves faces and identities, neither $2$-face of $x$ is an identity.
\end{proof}

A floating component of a $3$-molecule therefore need not yield a $3$-cell of the molecule that has identity $2$-faces and whose support contains all top generators of the component.

\begin{question}[Anchoring of pasting-labellable molecules]
\label{question:pcpd-anchoring}
Is every pasting-labellable $m$-molecule anchored for $m\geq3$ (\lk{definition.6.5.1}{Definition\nobreakspace 6.5.1\null })?
In particular, does the strict $3$-polygraph $X_{\mathrm{fl}}\in\Pol_3$ of \lk{definition.6.5.6}{Definition\nobreakspace 6.5.6\null } (\lk{example.6.5.7}{Example\nobreakspace 6.5.7\null }) belong to $\Pol_3^{\mathrm{htpy}}$?
\end{question}

\section{Composition along a directed poset}
\label{sec:pcpd-directed-interval}

\begin{definition}[Categories directed over a finite poset]
\label{def:pcpd-directed-categories}
Let $d\geq1$ and let $P$ be a finite poset, viewed as a discrete $0$-category in $\Catn{d}$ (\lk{section*.54}{Proposition\nobreakspace 1.1.24\null \nobreakspace\textup{{\textup  {(i)}}\null }}).
For $C\in\Catn{d}$ and objects $x,y\in C$, write
\[
  C(x,y):=\Hom_C(x,y)\in\Catn{d-1}
\]
(\lk{section*.337}{Lemma\nobreakspace 4.1.2\null \nobreakspace\textup{{\textup  {(ii)}}\null }}).
Write $\Catn{d}^{\mathrm{dir}}(P)\hookrightarrow(\Catn{d})_{P/}$ for the full subcategory of pairs $(C,f_0\colon P\to C)$ satisfying:
\begin{enumerate}[label=\textup{(\arabic*)}]
  \item\ilb{item:pcpd-directed-categories-object-space-condition-category} The induced map on objects is an equivalence
  \[
    f_0\colon P\xrightarrow{\simeq}(N_dC)_{0,\ldots,0}.
  \]
  \item\ilb{item:pcpd-directed-categories-trivial-endomorphism} For every $x\in P$, $C(x,x)\simeq\{\bullet\}$.
  \item\ilb{item:pcpd-directed-categories-vanishing-morphisms-against-directing-order} For every $x,y\in P$ with $x\not\leq y$, $C(x,y)=\varnothing$.
\end{enumerate}
\end{definition}

\begin{definition}[Segal strict-chain diagrams]
\label{def:pcpd-segal-chain-diagrams}
Let $d\geq1$ and let $P$ be a finite poset.
Let $\mathrm{Ch}(P)$ be the finite poset of nonempty strictly increasing chains $(x_0<\cdots<x_k)$ ($k\geq0$) in $P$, ordered by inclusion of vertex sets.
Let $\mathcal V\hookrightarrow\mathrm{Ch}(P)^{\op}$ be a subposet containing every singleton $(x)$ and every consecutive pair of each of its chains.
Write
\[
  \Fun^{\mathrm{Seg}}(\mathcal V,\Catn{d-1})
  \hookrightarrow\Fun(\mathcal V,\Catn{d-1})
\]
for the full subcategory of diagrams $F$ such that $F(x)\simeq\{\bullet\}$ for every $x\in P$ and, for every chain $(x_0<\cdots<x_k)$ in $\mathcal V$, the Segal map is an equivalence
\[
  F(x_0<\cdots<x_k)\xrightarrow{\simeq}\prod_{j=1}^k F(x_{j-1}<x_j).
\]
\end{definition}

\begin{construction}[Directed latching objects]
\label{con:pcpd-directed-latching}
Let $d\geq1$ and let $P$ be a finite poset, with the chain notation of \lk{definition.6.6.2}{Definition\nobreakspace 6.6.2\null }.
Let $\mathcal I\subseteq\{(x,y)\in P\times P:x<y\}$ be downward-closed: for every $(x,y)\in\mathcal I$ and $x\leq x'<y'\leq y$, require $(x',y')\in\mathcal I$.
Let $\mathcal U_{\mathcal I}\hookrightarrow\mathrm{Ch}(P)^{\op}$ be the cosieve consisting of all singletons and all chains $(x_0<\cdots<x_k)$ ($k\geq1$) with $(x_0,x_k)\in\mathcal I$.
For a minimal strict pair $(a,b)\notin\mathcal I$ in the interval-containment order $(x',y')\leq(x,y)$ defined by $x\leq x'<y'\leq y$, set $\mathcal I'=\mathcal I\cup\{(a,b)\}$.
Let $\mathrm{Ch}^\circ(a,b)\hookrightarrow\mathrm{Ch}(P)^{\op}$ be the finite poset of proper subdivisions
\[
  \sigma=(a=x_0<\cdots<x_r=b),\qquad r\geq2,
\]
ordered by reverse inclusion of interior vertices, and let
\[
  i_1\colon\mathcal U_{\mathcal I}\hookrightarrow
  \mathcal U_{\mathcal I}\cup\mathrm{Ch}^\circ(a,b)
\]
be the inclusion.
For $F\in\Fun^{\mathrm{Seg}}(\mathcal U_{\mathcal I},\Catn{d-1})$, set
\[
  L_{a,b}(F):=\colim_{\sigma\in\mathrm{Ch}^\circ(a,b)}\bigl((i_1)_*F\bigr)(\sigma)
  \qquad\text{in }\Catn{d-1},
\]
where $(i_1)_*$ denotes right Kan extension.
\end{construction}

\begin{lemma}[Composition along a directed poset]
\label{lem:pcpd-directed-interval}
Let $d\geq1$ and let $P$ be a finite poset, with directed categories and strict-chain diagrams as in \lk{definition.6.6.1}{Definition\nobreakspace 6.6.1\null } and \lk{definition.6.6.2}{Definition\nobreakspace 6.6.2\null }.
\begin{enumerate}[label=\textup{(\roman*)}]
  \item\ilb{item:pcpd-directed-interval-strict-chain-presentation-right-adjoint} \emph{Strict-chain presentation and right adjoint.}
  Restricting the outer Segal nerve induces an equivalence $\Catn{d}^{\mathrm{dir}}(P)\xrightarrow{\simeq}\Fun^{\mathrm{Seg}}(\mathrm{Ch}(P)^{\op},\Catn{d-1})$, $C\mapsto F_C$, and the full inclusion $I_P\colon\Catn{d}^{\mathrm{dir}}(P)\hookrightarrow(\Catn{d})_{P/}$ admits a right adjoint $R_P$ with $R_P(Z,f_0)(x,y)\simeq\Hom_Z(f_0(x),f_0(y))$ for all $x<y$.
  In particular, $I_P$ preserves small colimits, and pushouts in $\Catn{d}^{\mathrm{dir}}(P)$ coincide with pushouts in $\Catn{d}$.
  \item\ilb{item:pcpd-directed-interval-pushout-formula} \emph{Interval pushout formula.}
  For $C\in\Catn{d}^{\mathrm{dir}}(P)$ with strict-chain diagram $F_C$ under \lk{section*.626}{\textup{{\textup  {(i)}}\null }} and every pair $a<b$ in $P$, set
  \[
    L_{a,b}(C):=\colim_{\sigma\in\mathrm{Ch}^\circ(a,b)}F_C(\sigma)
    \simeq\colim_{\sigma=(a=x_0<\cdots<x_r=b)\in\mathrm{Ch}^\circ(a,b)}\prod_{j=1}^r C(x_{j-1},x_j)
    \qquad\text{in }\Catn{d-1},
  \]
  with its canonical composition map $L_{a,b}(C)\to C(a,b)$ induced by $F_C(\sigma)\to F_C(a<b)\simeq C(a,b)$. Here $L_{a,b}(C)\simeq L_{a,b}(F_C|_{\mathcal U_{\mathcal I}})$ for every downward-closed $\mathcal I$ in which $(a,b)$ is minimal missing.
  For every span $C_1\leftarrow C_0\to C_2$ in $\Catn{d}^{\mathrm{dir}}(P)$, its pushout $C=C_1\amalg_{C_0}C_2$ in $\Catn{d}$ belongs to $\Catn{d}^{\mathrm{dir}}(P)$, and for every pair $a<b$ in $P$ the pushout legs $C_i(a,b)\to C(a,b)$ and composition $L_{a,b}(C)\to C(a,b)$ induce an equivalence
  \[
    \bigl(C_1(a,b)\amalg_{C_0(a,b)}C_2(a,b)\bigr)
    \mathop{\amalg}_{L_{a,b}(C_1)\amalg_{L_{a,b}(C_0)}L_{a,b}(C_2)}L_{a,b}(C)
    \xrightarrow{\ \simeq\ }C(a,b).
  \]
\end{enumerate}
\end{lemma}
\begin{proof}[prf:pcpd-directed-interval]
\emph{Step~1: strict-chain presentation and right adjoint~\lk{section*.626}{\textup{{\textup  {(i)}}\null }}.}
Set $\cE=\Fun((\Delta^{\op})^{d-1},\Spa)$.
By \lk{theorem.A.3.6}{Theorem\nobreakspace A.3.6\null }, the reduced complete Segal nerve restricts to a fully faithful embedding $N_d^{\mathrm{out}}\colon\Catn{d}\hookrightarrow\Fun(\Delta^{\op},\Catn{d-1})$, $C\mapsto([m]\mapsto(N_dC)_{m,-})$, whose essential image consists of Segal objects $X$ with $X_0\in\Spa\hookrightarrow\Catn{d-1}$ and $X_{\bullet,\mathbf0}\in\Fun(\Delta^{\op},\Spa)$ complete (\lk{notation.2.2.1}{Notation\nobreakspace 2.2.1\null }, \lk{definition.1.1.13}{Definition\nobreakspace 1.1.13\null }).
For every small set $S$, coproducts in $\Spa$ are disjoint and universal (\cite[{Example~7.7.4.7, \href{https://kerodon.net/tag/05VE}{Tag\nobreakspace 05VE}}]{Lur18}, \cite[{Proposition~7.7.4.9, \href{https://kerodon.net/tag/05VG}{Tag\nobreakspace 05VG}}]{Lur18}, \cite[{Corollary~7.7.4.12, \href{https://kerodon.net/tag/05VL}{Tag\nobreakspace 05VL}}]{Lur18}), and a pointwise coproduct $Y=\coprod_{s\in S}Y_s$ in $\cE$ lies in $\Catn{d-1}$ if and only if each $Y_s$ does: the backward direction transfers reducedness, Segalness, and completeness from summands along $\Map(K,\const_S)\simeq S$ ($K\in\{\Delta^m,I[m],\mathrm{N}J\}$, \lk{section*.54}{Proposition\nobreakspace 1.1.24\null \nobreakspace\textup{{\textup  {(i)}}\null }}, \lk{notation.2.2.1}{Notation\nobreakspace 2.2.1\null }), and the forward direction extracts $Y_s\simeq Y\times_{\const_S}\{s\}$ by limit closure of $\Catn{d-1}\hookrightarrow\cE$.

Applying \cite[{Theorem~8.4.0.3, \href{https://kerodon.net/tag/03W9}{Tag\nobreakspace 03W9}}]{Lur18} and \cite[{Proposition~8.4.8.6, \href{https://kerodon.net/tag/03WX}{Tag\nobreakspace 03WX}}]{Lur18} to the fully faithful embedding $\Delta_{/P}\hookrightarrow\PSh(\Delta)_{/\mathrm{N}(P)}$ (\cite[{Proposition~7.1.4.26, \href{https://kerodon.net/tag/02KB}{Tag\nobreakspace 02KB}}]{Lur18}, \cite[{Corollary~7.1.4.27, \href{https://kerodon.net/tag/02KC}{Tag\nobreakspace 02KC}}]{Lur18}, \cite[{Theorem~8.3.3.13, \href{https://kerodon.net/tag/03NJ}{Tag\nobreakspace 03NJ}}]{Lur18}, \cite[{Theorem~8.4.2.1, \href{https://kerodon.net/tag/03W2}{Tag\nobreakspace 03W2}}]{Lur18}, \cite[{Definition~8.4.1.15, \href{https://kerodon.net/tag/03VP}{Tag\nobreakspace 03VP}}]{Lur18}, \cite[{Lemma~8.4.9.7, \href{https://kerodon.net/tag/06MT}{Tag\nobreakspace 06MT}}]{Lur18}, \cite[{Proposition~8.5.5.5, \href{https://kerodon.net/tag/040X}{Tag\nobreakspace 040X}}]{Lur18}) yields an equivalence $\PSh(\Delta_{/P})\xrightarrow{\simeq}\PSh(\Delta)_{/\mathrm{N}(P)}$.
Applying $\Fun((\Delta^{\op})^{d-1},-)$ and restricting to summands in $\Catn{d-1}$ by the coproduct criterion gives an equivalence
\[
  \Phi_P\colon\Fun(\Delta^{\op},\Catn{d-1})_{/\mathrm{N}(P)}\xrightarrow{\ \simeq\ }\Fun\bigl((\Delta_{/P})^{\op},\Catn{d-1}\bigr),
\]
taking $X\to\mathrm{N}(P)$ to the fibre functor $\widetilde X([m],\sigma)=X_m\times_{\mathrm{N}(P)_m}\{\sigma\}$.

Let $e_0\colon\{[0]\}\hookrightarrow\Delta^{\op}$ be the inclusion, with right Kan extension $((e_0)_*A)_m\simeq A^{m+1}$ (\cite[{Proposition~7.3.5.1, \href{https://kerodon.net/tag/0300}{Tag\nobreakspace 0300}}]{Lur18}), so $\mathrm{N}(P)\hookrightarrow(e_0)_*P$ is the subobject of weakly increasing tuples.
Define $Q_P\colon(\Catn{d})_{P/}\to\Fun(\Delta^{\op},\Catn{d-1})_{/\mathrm{N}(P)}$ by the pullback
\[
  Q_P(Z,f_0):=N_d^{\mathrm{out}}(Z)\mathop{\times}_{(e_0)_*(Z_0)}\mathrm{N}(P)
\]
along the unit $N_d^{\mathrm{out}}(Z)\to(e_0)_*(Z_0)$ and $\mathrm{N}(P)\hookrightarrow(e_0)_*P\xrightarrow{(e_0)_*(f_0)}(e_0)_*(Z_0)$.
For every $C\in\Catn{d}^{\mathrm{dir}}(P)$, the unit $N_d^{\mathrm{out}}(C)\to(e_0)_*P$ already factors through $\mathrm{N}(P)$ because $C(x,y)=\varnothing$ for $x\not\leq y$, so $Q_P(C)\xrightarrow{\simeq}N_d^{\mathrm{out}}(C)$.
Using full faithfulness of $N_d^{\mathrm{out}}$, the adjunction $e_0^*\dashv(e_0)_*$, and the pullback universal property of $Q_P(Z,f_0)$, we obtain for every $C\in\Catn{d}^{\mathrm{dir}}(P)$ and $(Z,f_0)\in(\Catn{d})_{P/}$ a natural equivalence
\[
  \Map_{(\Catn{d})_{P/}}(C,Z)\simeq\Map_{\Fun(\Delta^{\op},\Catn{d-1})_{/\mathrm{N}(P)}}\bigl(Q_P(C),\,Q_P(Z,f_0)\bigr).
\]

Let $\iota\colon\mathrm{Ch}(P)\hookrightarrow\Delta_{/P}$ be the full inclusion of strictly increasing chains, and let $\mathrm{red}\colon\Delta_{/P}\to\mathrm{Ch}(P)$ collapse adjacent repeated vertices.
Then $\mathrm{red}\dashv\iota$ with $\mathrm{red}\circ\iota=\id$, whence $\iota^{\op}\dashv\mathrm{red}^{\op}$ and therefore $(\mathrm{red}^{\op})^*\dashv(\iota^{\op})^*$ on $\Fun(-,\Catn{d-1})$ with $(\mathrm{red}^{\op})^*$ fully faithful.
Set $\widetilde R_P(Z,f_0):=(\iota^{\op})^*\Phi_P(Q_P(Z,f_0))\in\Fun(\mathrm{Ch}(P)^{\op},\Catn{d-1})$.
For every $(Z,f_0)\in(\Catn{d})_{P/}$, the fibre of $Q_P(Z,f_0)_0\simeq P$ over $(x)$ is $\{\bullet\}$, and by Segalness of $N_d^{\mathrm{out}}(Z)$ the fibre over $(x_0<\cdots<x_k)$ is $\prod_{j=1}^k\Hom_Z(f_0(x_{j-1}),f_0(x_j))$, so $\widetilde R_P(Z,f_0)$ lands in $\Fun^{\mathrm{Seg}}(\mathrm{Ch}(P)^{\op},\Catn{d-1})$.
For $C\in\Catn{d}^{\mathrm{dir}}(P)$, each surjection $\alpha\twoheadrightarrow\mathrm{red}(\alpha)$ in $\Delta_{/P}$ inserts factors $C(x,x)\simeq\{\bullet\}$, hence induces an equivalence on $\Phi_P(Q_P(C))$, giving $\Phi_P(Q_P(C))\simeq(\mathrm{red}^{\op})^*\widetilde R_P(C)$.
By $(\mathrm{red}^{\op})^*\dashv(\iota^{\op})^*$, we obtain naturally in $C\in\Catn{d}^{\mathrm{dir}}(P)$ and $(Z,f_0)\in(\Catn{d})_{P/}$
\[
  \Map_{(\Catn{d})_{P/}}(C,Z)
  \simeq\Map_{\Fun^{\mathrm{Seg}}(\mathrm{Ch}(P)^{\op},\Catn{d-1})}\bigl(\widetilde R_P(C),\,\widetilde R_P(Z,f_0)\bigr).
\]
Thus $E_P:=\widetilde R_P|_{\Catn{d}^{\mathrm{dir}}(P)}$ is fully faithful.
Conversely, for every $G\in\Fun^{\mathrm{Seg}}(\mathrm{Ch}(P)^{\op},\Catn{d-1})$, the object $X=\Phi_P^{-1}((\mathrm{red}^{\op})^*G)\to\mathrm{N}(P)$ has $X_0\simeq P$ and is Segal in $\Catn{d-1}$; moreover, antisymmetry of $P$ forces $\Map(\mathrm{N}J,\mathrm{N}(P))\simeq P$, so $\Map(\mathrm{N}J,X_{\bullet,\mathbf0})\simeq\coprod_{x\in P}\Map(\mathrm{N}J,\ast)\simeq P=X_{0,\mathbf0}$ and $X_{\bullet,\mathbf0}$ is complete by \lk{proposition.A.3.12}{Proposition\nobreakspace A.3.12\null }.
Hence $X=N_d^{\mathrm{out}}(C)$ for $C\in\Catn{d}^{\mathrm{dir}}(P)$ with $E_P(C)\simeq G$, proving that $E_P$ is an equivalence.
Setting $R_P:=E_P^{-1}\circ\widetilde R_P$, the unit $\id\simeq R_P\circ I_P$ together with the natural equivalence of mapping spaces displayed above exhibits $I_P\dashv R_P$ \cite[{Corollary~6.2.6.5, \href{https://kerodon.net/tag/02FX}{Tag\nobreakspace 02FX}}]{Lur18}.
Therefore $I_P$ preserves small colimits \cite[{Corollary~7.1.4.28, \href{https://kerodon.net/tag/02KE}{Tag\nobreakspace 02KE}}]{Lur18}, and because $(\Catn{d})_{P/}\to\Catn{d}$ is a left fibration \cite[{Proposition~4.3.6.1, \href{https://kerodon.net/tag/018F}{Tag\nobreakspace 018F}}]{Lur18} and the span category $\Lambda_0^2$ is weakly contractible, $(\Catn{d})_{P/}\to\Catn{d}$ creates pushouts \cite[{Corollary~7.1.7.4, \href{https://kerodon.net/tag/02KS}{Tag\nobreakspace 02KS}}]{Lur18}, proving~\lk{section*.626}{\textup{{\textup  {(i)}}\null }}.

\emph{Step~2: sieve--cosieve gluing.}
Let $\cC$ be a small $\infty$-category partitioned into a full sieve $j\colon S\hookrightarrow\cC$ and complementary full cosieve $k\colon T\hookrightarrow\cC$, and let $\cB$ be a cocomplete $\infty$-category.
We claim that the functor
\[
  \Phi\colon\Fun(\cC,\cB)
  \longrightarrow\Fun(S,\cB)\mathop{\times}_{k^*j_!,\;\Fun(T,\cB),\;\ev_0}\Fun\bigl([1],\Fun(T,\cB)\bigr),
  \qquad F\longmapsto\bigl(j^*F,\;k^*j_!j^*F\to k^*F\bigr)
\]
(\cite[{Corollary~7.3.6.3, \href{https://kerodon.net/tag/030B}{Tag\nobreakspace 030B}}]{Lur18}) is an equivalence with inverse $\Psi(H,\;\alpha\colon k^*j_!H\to G)=j_!H\amalg_{k_!k^*j_!H}k_!G$.
Indeed, checking pointwise \cite[{Proposition~7.1.8.2, \href{https://kerodon.net/tag/05QG}{Tag\nobreakspace 05QG}}]{Lur18} via \cite[{Corollary~7.3.5.8, \href{https://kerodon.net/tag/0307}{Tag\nobreakspace 0307}}]{Lur18} and \cite[{Corollary~7.3.6.15, \href{https://kerodon.net/tag/030S}{Tag\nobreakspace 030S}}]{Lur18}: for $F\in\Fun(\cC,\cB)$, the counit square $\Psi(\Phi(F))=j_!j^*F\amalg_{k_!k^*j_!j^*F}k_!k^*F\to F$ is an equivalence on $S$ (where $k_!(-)=\varnothing$ and $j^*j_!\simeq\id$) and on $T$ (where $k^*k_!\simeq\id$); conversely, for $F=\Psi(H,\alpha)$, applying $j^*$ gives $j^*F\simeq j^*j_!H\simeq H$ (as $j^*k_!=\varnothing$) and applying $k^*$ pushes out $k^*k_!(\alpha)$ along the equivalence $k^*k_!k^*j_!H\xrightarrow{\simeq}k^*j_!H$, recovering $(H,\alpha)$.

\emph{Step~3: single-pair extension.}
Use the data of \lk{construction.6.6.3}{Construction\nobreakspace 6.6.3\null }.
Right Kan extension along $i_1$ sends $F\in\Fun^{\mathrm{Seg}}(\mathcal U_{\mathcal I},\Catn{d-1})$ to a diagram on $\mathrm{Ch}^\circ(a,b)$ with $((i_1)_*F)(\sigma)\simeq\prod_{j=1}^r F(x_{j-1}<x_j)$ and colimit
\[
  L_{a,b}(F)=\colim_{\sigma\in\mathrm{Ch}^\circ(a,b)}\bigl((i_1)_*F\bigr)(\sigma)
  \simeq\colim_{\sigma\in\mathrm{Ch}^\circ(a,b)}\prod_{j=1}^r F(x_{j-1}<x_j)
  \qquad\text{in }\Catn{d-1}.
\]
Restriction to $\mathcal U_{\mathcal I}$ together with the canonical map $L_{a,b}(G|_{\mathcal U_{\mathcal I}})\to G(a<b)$ induced by the restriction maps $G(\sigma)\to G(a<b)$ ($\sigma\in\mathrm{Ch}^\circ(a,b)$) is an equivalence of $\infty$-categories
\[
  \Fun^{\mathrm{Seg}}(\mathcal U_{\mathcal I'},\Catn{d-1})
  \xrightarrow{\ \simeq\ }
  \Fun^{\mathrm{Seg}}(\mathcal U_{\mathcal I},\Catn{d-1})\mathop{\times}_{L_{a,b},\;\Catn{d-1},\;\ev_0}\Fun\bigl([1],\Catn{d-1}\bigr).
\]
We establish the displayed colimit and equivalence as follows.
In this step every subset of $\mathrm{Ch}(P)^{\op}$ carries the induced order, and $\sqcup$ denotes the disjoint union of underlying sets.
Write $\mathcal U=\mathcal U_{\mathcal I}$, $\mathcal U'=\mathcal U_{\mathcal I'}$, and $\mathcal U_1=\mathcal U\cup\mathrm{Ch}^\circ(a,b)$, so that $\mathcal U'=\mathcal U_1\sqcup\{(a<b)\}=\mathcal U\sqcup\mathrm{Ch}^\circ(a,b)\sqcup\{(a<b)\}$.
Each of $\mathcal U$, $\mathcal U_1$, and $\mathcal U'$ contains every singleton and every consecutive pair of its chains, so $\Fun^{\mathrm{Seg}}(-,\Catn{d-1})$ is defined on all three.

\emph{Right Kan extension on $\mathcal U_1$.}
Let $F\in\Fun^{\mathrm{Seg}}(\mathcal U,\Catn{d-1})$ and $\sigma=(a=x_0<\cdots<x_r=b)\in\mathrm{Ch}^\circ(a,b)$ ($r\geq2$).
An object $\tau\in\mathcal U_{\sigma/}$ is a subchain of $\sigma$ omitting $x_0$ or $x_r$, hence contained in $\sigma_{\leq r-1}=(x_0<\cdots<x_{r-1})$ or $\sigma_{\geq1}=(x_1<\cdots<x_r)$.
In the cospan subposet $\mathcal D(\sigma)=\{\sigma_{\leq r-1}\to\sigma_{[1,r-1]}\leftarrow\sigma_{\geq1}\}\hookrightarrow\mathcal U_{\sigma/}$ (where $\sigma_{[1,r-1]}=(x_1<\cdots<x_{r-1})$ is nonempty since $r\geq2$), for every $\tau\in\mathcal U_{\sigma/}$ the slice $\mathcal D(\sigma)_{/\tau}$ is $\{\sigma_{\leq r-1}\}$ (if $x_0\in\tau$), $\{\sigma_{\geq1}\}$ (if $x_r\in\tau$), or all of $\mathcal D(\sigma)$ (if $x_0,x_r\notin\tau$, with terminal object $\sigma_{[1,r-1]}$), hence always weakly contractible.
By the dual of Quillen's Theorem~A (\lk{section*.3053}{Proposition\nobreakspace A.1.3\null \nobreakspace\textup{{\textup  {(ii)}}\null }}), $\mathcal D(\sigma)\hookrightarrow\mathcal U_{\sigma/}$ is initial, so pointwise right Kan extension (\cite[{Proposition~7.3.5.1, \href{https://kerodon.net/tag/0300}{Tag\nobreakspace 0300}}]{Lur18}) gives
\[
  \bigl((i_1)_*F\bigr)(\sigma)
  \simeq F(\sigma_{\leq r-1})\mathop{\times}_{F(\sigma_{[1,r-1]})}F(\sigma_{\geq1})
  \simeq\prod_{j=1}^r F(x_{j-1}<x_j).
\]
Thus $F_1\in\Fun(\mathcal U_1,\Catn{d-1})$ with $i_1^*F_1\in\Fun^{\mathrm{Seg}}(\mathcal U,\Catn{d-1})$ lies in $\Fun^{\mathrm{Seg}}(\mathcal U_1,\Catn{d-1})$ if and only if $F_1\xrightarrow{\simeq}(i_1)_*i_1^*F_1$, so restriction gives an equivalence $i_1^*\colon\Fun^{\mathrm{Seg}}(\mathcal U_1,\Catn{d-1})\xrightarrow{\simeq}\Fun^{\mathrm{Seg}}(\mathcal U,\Catn{d-1})$ (dual of \cite[{Corollary~7.3.6.15, \href{https://kerodon.net/tag/030S}{Tag\nobreakspace 030S}}]{Lur18}).

\emph{Removing singletons.}
Let $S_0=\{(x):x\in P\}$.
Let $\mathcal V\in\{\mathcal U,\mathcal U_1,\mathcal U'\}$.
Then $S_0$ is a discrete full cosieve in $\mathcal V$, with complementary full sieve $u_{\mathcal V}\colon\mathcal V^+:=\mathcal V\setminus S_0\hookrightarrow\mathcal V$ of chains of length at least $1$.
Write $\Fun^{\mathrm{Seg}}(\mathcal V^+,\Catn{d-1})\hookrightarrow\Fun(\mathcal V^+,\Catn{d-1})$ for the full subcategory of diagrams satisfying the Segal equivalence on every chain of $\mathcal V^+$.
For every $(x)\in S_0$, we have $(\mathcal V^+)_{(x)/}=\varnothing$.
Hence pointwise right Kan extension $(u_{\mathcal V})_*$ is fully faithful and assigns the terminal object $\{\bullet\}$ of $\Catn{d-1}$ to every $(x)\in S_0$ (\cite[{Corollary~7.3.5.8, \href{https://kerodon.net/tag/0307}{Tag\nobreakspace 0307}}]{Lur18}, \cite[{dual of Corollary~7.3.6.15, \href{https://kerodon.net/tag/030S}{Tag\nobreakspace 030S}}]{Lur18}).
Therefore $u_{\mathcal V}^*$ restricts to an equivalence
\[
  u_{\mathcal V}^*\colon\Fun^{\mathrm{Seg}}(\mathcal V,\Catn{d-1})
  \xrightarrow{\ \simeq\ }
  \Fun^{\mathrm{Seg}}(\mathcal V^+,\Catn{d-1}).
\]

\emph{Gluing at $(a<b)$.}
We have $\mathcal U_1^+=\mathcal U^+\sqcup\mathrm{Ch}^\circ(a,b)$ and $\mathcal U'^+=\mathcal U_1^+\sqcup\{(a<b)\}$.
Every nonempty proper subchain of $(a<b)$ is a singleton and therefore absent from $\mathcal U'^+$.
Hence $k\colon\{(a<b)\}\hookrightarrow\mathcal U'^+$ is a full cosieve with complementary full sieve $j\colon\mathcal U_1^+\hookrightarrow\mathcal U'^+$.
No chain $\sigma=(x_0<\cdots<x_r)\in\mathcal U^+$ contains $\{a,b\}$: otherwise $x_0\leq a<b\leq x_r$ and downward closure of $\mathcal I$ would give $(a,b)\in\mathcal I$.
Conversely, every chain in $\mathrm{Ch}^\circ(a,b)$ contains $\{a,b\}$.
Thus $(\mathcal U_1^+)_{/(a<b)}=\mathrm{Ch}^\circ(a,b)$, and for every $H\in\Fun(\mathcal U_1^+,\Catn{d-1})$, pointwise left Kan extension (\cite[{Proposition~7.3.5.1, \href{https://kerodon.net/tag/0300}{Tag\nobreakspace 0300}}]{Lur18}) gives the equivalence
\[
  (k^*j_!H)(a<b)\simeq\colim_{\sigma\in\mathrm{Ch}^\circ(a,b)}H(\sigma).
\]
Apply Step~2 to the sieve $j$ and the cosieve $k$ in $\mathcal U'^+$, with $\cB=\Catn{d-1}$.
Since the Segal condition at the length-$1$ chain $(a<b)$ is vacuous, Step~2 restricts to an equivalence
\[
  \Fun^{\mathrm{Seg}}(\mathcal U'^+,\Catn{d-1})
  \xrightarrow{\ \simeq\ }
  \Fun^{\mathrm{Seg}}(\mathcal U_1^+,\Catn{d-1})\mathop{\times}_{k^*j_!,\;\Catn{d-1},\;\ev_0}\Fun\bigl([1],\Catn{d-1}\bigr).
\]
For every $F\in\Fun^{\mathrm{Seg}}(\mathcal U,\Catn{d-1})$, substituting the equivalences $u_{\mathcal U'}^*$, $u_{\mathcal U_1}^*$, and $i_1^*$ identifies $k^*j_!u_{\mathcal U_1}^*(i_1)_*F$ with $L_{a,b}(F)$.
Under these equivalences, every $G\in\Fun^{\mathrm{Seg}}(\mathcal U',\Catn{d-1})$ maps to $(G|_{\mathcal U},\;L_{a,b}(G|_{\mathcal U})\to G(a<b))$.

\emph{Step~4: interval pushout formula~\lk{section*.627}{\textup{{\textup  {(ii)}}\null }}.}
In a pullback $\mathcal G=\mathcal A\times_{L,\;\mathcal B,\;\ev_0}\Fun([1],\mathcal B)$ where $\mathcal A$ and $\mathcal B$ admit pushouts (for a functor $L\colon\mathcal A\to\mathcal B$), given a span $X_1\leftarrow X_0\to X_2$ in $\mathcal G$ with $X_i=(A_i,\alpha_i\colon LA_i\to D_i)$, set $A=A_1\amalg_{A_0}A_2$, $D=(D_1\amalg_{D_0}D_2)\amalg_{LA_1\amalg_{LA_0}LA_2}LA$, and $X=(A,\alpha\colon LA\to D)$ with canonical pushout leg $\alpha$.
For every $Y=(Z,\zeta\colon LZ\to W)\in\mathcal G$, substituting the pushout mapping-space formula for $D$ cancels $\Map_{\mathcal B}(LA,W)$:
\begin{equations*}[rL]
    \Map_{\mathcal G}(X,Y)
    &\simeq\Map_{\mathcal A}(A,Z)\mathop{\times}_{\Map_{\mathcal B}(LA,W)}\Map_{\mathcal B}(D,W)\\
    &\simeq\Map_{\mathcal A}(A_1\amalg_{A_0}A_2,Z)\mathop{\times}_{\Map_{\mathcal B}(LA_1\amalg_{LA_0}LA_2,W)}\Map_{\mathcal B}(D_1\amalg_{D_0}D_2,W)\\
    &\simeq\Map_{\mathcal G}(X_1,Y)\mathop{\times}_{\Map_{\mathcal G}(X_0,Y)}\Map_{\mathcal G}(X_2,Y)
  \end{equations*}
(\cite[{dual of Variant~7.3.8.5, \href{https://kerodon.net/tag/06AZ}{Tag\nobreakspace 06AZ}}]{Lur18}).
Thus $X=(A,\alpha)$ is the pushout in $\mathcal G$, and $\mathcal G\to\mathcal A$ preserves pushouts.

Filter the finite set $\mathcal I_{\mathrm{all}}=\{(x,y)\in P\times P:x<y\}$ as $\varnothing=\mathcal I_0\subset\mathcal I_1\subset\cdots\subset\mathcal I_N=\mathcal I_{\mathrm{all}}$ by adjoining one minimal missing pair $(a_t,b_t)\notin\mathcal I_{t-1}$ at each step (for example, ordered by increasing interval size $\#\{z\in P:a_t\leq z\leq b_t\}$).
At $t=0$, $\Fun^{\mathrm{Seg}}(\mathcal U_\varnothing,\Catn{d-1})\simeq\ast$.
Inducting on $t=1,\ldots,N$ via Step~3 and the pullback pushout formula shows that each restriction $\Fun^{\mathrm{Seg}}(\mathcal U_{\mathcal I_t},\Catn{d-1})\to\Fun^{\mathrm{Seg}}(\mathcal U_{\mathcal I_{t-1}},\Catn{d-1})$ preserves pushouts and computes $C(a_t,b_t)$ by the stated formula.
At $t=N$ ($\mathcal U_{\mathcal I_N}=\mathrm{Ch}(P)^{\op}$), Step~1 identifies pushouts in $\Catn{d}^{\mathrm{dir}}(P)$ with pushouts in $\Catn{d}$, proving~\lk{section*.627}{\textup{{\textup  {(ii)}}\null }}.
\end{proof}

\endgroup 
\begingroup 
\nn{}

\chapter{Molecules with occurrences}
\label{chap:mocc-occurrences}

An object of $\Mol_n^+$ is an $n$-molecule, and an inert morphism is an occurrence, given by single-hole substitution (\lk{definition.7.1.21}{Definition\nobreakspace 7.1.21\null }).
Single-hole substitution is a left fibration (\lk{theorem.7.1.20}{Theorem\nobreakspace 7.1.20\null }).
Staircase recognition assembles nested occurrences into $\Mol_n^+$ with its active--inert factorization system (\lk{theorem.7.1.41}{Theorem\nobreakspace 7.1.41\null }) and realization functor $\rho_n\colon\Mol_n^+\to\Catn{n}$ (\lk{construction.7.1.44}{Construction\nobreakspace 7.1.44\null }).
Every generator of an $n$-molecule has a contractible space of occurrences (\lk{theorem.7.2.35}{Theorem\nobreakspace 7.2.35\null }).
Hence the $k$-generator one-hole lifts of a cell in a free category identify with the $k$-generators of its support (\lk{corollary.7.2.36}{Corollary\nobreakspace 7.2.36\null }).
On globular molecules, $\Mol_n^+$ recovers $\Theta_n$ (\lk{proposition.7.3.15}{Proposition\nobreakspace 7.3.15\null }).
If the mark of an $n$-molecule directed over a finite poset runs from the least element $\mathbf 0$ to the greatest element $\mathbf 1$, then totality reduces to contractibility of the one-hole lift spaces of its component in the hom from $\mathbf 0$ to $\mathbf 1$ and of the groupoid completions of the homs from $\mathbf 0$ and to $\mathbf 1$ (\lk{theorem.7.3.12}{Theorem\nobreakspace 7.3.12\null }).
In particular the Gray cylinders $c_i\otimes^{\mathrm{Cam}} c_1$ are total (\lk{corollary.7.3.16}{Corollary\nobreakspace 7.3.16\null }).
The algebraic pattern $(\Mol_n^+)^{\op}$ is soundly extendable (\lk{proposition.7.4.12}{Proposition\nobreakspace 7.4.12\null }).
Segal presheaves on $\Mol_n^+$ agree via $\rho_n^*$ with those on $\underline{\Mol}_n$ (\lk{theorem.7.4.7}{Theorem\nobreakspace 7.4.7\null }).
Nerves of $(\infty,n)$-categories are detected by completeness on $\Theta_n$ (\lk{corollary.7.4.9}{Corollary\nobreakspace 7.4.9\null }).
A representable presheaf is Segal exactly when its representing molecule is total (\lk{proposition.7.4.13}{Proposition\nobreakspace 7.4.13\null }).
The walking scalar $\mathsf b_n$ fails this test for $n\geq2$.
Hence $(\Mol_n^+)^{\op}$ is not saturated (\lk{proposition.7.4.15}{Proposition\nobreakspace 7.4.15\null }).

This chapter relies on \lk{section.A.1}{Section\nobreakspace A.1\null }, \lk{section.A.2}{Section\nobreakspace A.2\null }, \lk{section.A.3}{Section\nobreakspace A.3\null }, and \lk{section.A.6}{Section\nobreakspace A.6\null } of the literature appendix.

\section{The \texorpdfstring{$\infty$-category $\Mol_n^+$}{infinity-category Mol\_n\^{}+}}
\label{sec:mocc-plus-category}

\begin{convention}[Positive dimension]
\label{conv:mocc-positive-dimension}
In this section $n\geq1$; the degenerate case $n=0$ is recorded in \lk{convention.7.1.47}{Convention\nobreakspace 7.1.47\null }.
\end{convention}

\subsection{Substitution spans and their pushouts}
\label{sec:mocc-substitution}

\begin{definition}[Frames]
\label{def:mocc-frames}
A \emph{frame} is a morphism $t\colon A\to Y$ in $\Catn{n}$ from the underlying category of an $n$-atom $(A,a)$ (\lk{definition.3.3.1}{Definition\nobreakspace 3.3.1\null }) such that $(Y,t(a))\in\Mol_n$ and $t\colon(A,a)\to(Y,t(a))$ induces an equivalence of profiles $\partial t\colon\partial A\xrightarrow{\simeq}\partial Y$ in $\partial\Mol_n$ (\lk{theorem.3.2.3}{Theorem\nobreakspace 3.2.3\null }).
\end{definition}

\begin{definition}[Substitution spans]
\label{def:mocc-substitution-spans}
A \emph{substitution span} is a span
\[
  \xi=\bigl(S\xleftarrow{\ u\ }A\xrightarrow{\ t\ }X\bigr)
\]
in $\Catn{n}$ equipped with active marks $s\colon c_n\actto S$, $a\colon c_n\actto A$, and $x\colon c_n\actto X$ such that:
\begin{enumerate}[label=\textup{(\arabic*)}]
  \item\ilb{item:mocc-substitution-spans-molecular-objects-distinguished-atom-span} $(S,s)$ and $(X,x)$ lie in $\Mol_n$, and $(A,a)$ is an $n$-atom (\lk{definition.3.3.1}{Definition\nobreakspace 3.3.1\null });
  \item\ilb{item:mocc-substitution-spans-inert-leg-span} $u\colon A\inertto S$ is inert (\lk{definition.1.2.11}{Definition\nobreakspace 1.2.11\null });
  \item\ilb{item:mocc-substitution-spans-profile-preserving-active-leg} $t\colon(A,a)\to(X,x)$ is a morphism in $\Mol_n$ whose underlying functor $t\colon A\to X$ is a frame (\lk{definition.7.1.2}{Definition\nobreakspace 7.1.2\null }).
\end{enumerate}
The $n$-cell $e:=u(a)\colon c_n\to S$ is called the \emph{hole} of $\xi$.
\end{definition}

\begin{definition}[The $\infty$-category of substitution spans]
\label{def:mocc-substitution-span-category}
Consider the fibre product whose first factor $\Fun([1],\Catn{n})\times_{\Catn{n}\times\Catn{n}}(\Mol_n\times\Mol_n)$ records a morphism $u\colon A\to S$ in $\Catn{n}$ between objects of $\Mol_n$, whose second factor $\Fun([1],\Mol_n)$ records a morphism $t\colon A\to X$ in $\Mol_n$, and whose outer fibre product matches both factors at their common source $A\in\Mol_n$.
Define $\SubSpan_n$ to be the full subcategory of
\[
  \Bigl(\Fun([1],\Catn{n})\mathop{\times}_{\Catn{n}\times\Catn{n}}(\Mol_n\times\Mol_n)\Bigr)\mathop{\times}_{\Mol_n}\Fun([1],\Mol_n)
\]
spanned by the substitution spans (\lk{definition.7.1.3}{Definition\nobreakspace 7.1.3\null }).
Write $\host,\ins\colon\SubSpan_n\to\Mol_n$ for evaluation at the left and right ends,
\[
  \host(\xi)=(S,s),
  \qquad
  \ins(\xi)=(X,x),
\]
selecting the \emph{host} molecule and the \emph{inserted} molecule of $\xi=(S\xleftarrow{u}A\xrightarrow{t}X)$.
\end{definition}

\begin{construction}[Substitution pushouts]
\label{con:mocc-substitution-pushouts}
For every substitution span $\xi=(S\xleftarrow{u}A\xrightarrow{t}X)\in\SubSpan_n$ with hole $e=u(a)$ (\lk{definition.7.1.3}{Definition\nobreakspace 7.1.3\null }), form the pushout in $\Catn{n}$
\[
  \dg{74}{150.5378pt}{28.16872pt}{30.3846pt}
\]
also written $S\circ_e X$, and endow $\subst(\xi)$ with the mark $j_\xi(s)\colon c_n\to\subst(\xi)$.
By pushout functoriality, $\xi\mapsto(\subst(\xi),j_\xi(s))$ defines a functor $\subst\colon\SubSpan_n\to(\Catn{n})_{c_n/}$.
\end{construction}

\begin{definition}[Trivial substitution spans]
\label{def:mocc-trivial-spans}
Using the adjunction $\At\dashv\partial$ (\lk{theorem.3.3.3}{Theorem\nobreakspace 3.3.3\null }), define on $(X,x)\in\Mol_n$ the span
\[
  \eta(X):=\bigl(\At(\partial X)\xleftarrow{\ \id\ }\At(\partial X)\xrightarrow{\ \varepsilon_X\ }X\bigr).
\]
A substitution span is \emph{trivial} if it lies in the essential image of $\eta$.
\end{definition}

\begin{construction}[The hole complement]
\label{con:mocc-hole-complement}
For every $S\in\Mol_n$, the space $\Gen_n(S)$ is finite and discrete (\lk{lemma.3.4.3}{Lemma\nobreakspace 3.4.3\null }), so for every subset $J\subseteq\Gen_n(S)$, deleting $J$ from $\Gen_n(S)$ defines a subcomputad $\Gen(S^{-J})\to\Gen(S)$; write $S^{-J}:=\Free(\Gen(S^{-J}))\in\Free_n$ for its realization (\lk{theorem.2.6.2}{Theorem\nobreakspace 2.6.2\null }).
For $\xi=(S\xleftarrow{u}A\xrightarrow{t}X)\in\SubSpan_n$ with hole $e=u(a)$, write $A_{<n}:=A_{\leq n-1}$ with truncation inclusion $\iota_A\colon A_{<n}\inertto A$ (\lk{corollary.2.4.1}{Corollary\nobreakspace 2.4.1\null }), and let $\Gen(S^-):=\Gen(S^{-\im(\Gen_n(u))})$ be obtained by deleting the image of $\Gen_n(u)\colon\Gen_n(A)\to\Gen_n(S)$ (\lk{definition.3.3.1}{Definition\nobreakspace 3.3.1\null }, \lk{lemma.3.4.3}{Lemma\nobreakspace 3.4.3\null }).
Let $k^-\colon S^-\inertto S$ be its realization; we call $S^-$ the \emph{hole complement} of $\xi$.
Let $r\colon A_{<n}\inertto S^-$ be the composite
\[
  A_{<n}\xrightarrow{\ \Free(\Gen(u)_{<n})\ }S_{<n}\simeq(S^-)_{<n}\xrightarrow{\ \iota_{S^-}\ }S^-,
\]
where $\iota_{S^-}$ is the truncation inclusion of $S^-$.
\end{construction}

\begin{proposition}[Substitution is an inert pushout of computads]
\label{prop:mocc-substitution-context}
Let $\xi=(S\xleftarrow{u}A\xrightarrow{t}X)\in\SubSpan_n$ have hole $e=u(a)$, substitution pushout $\subst(\xi)=S\circ_e X$, and hole complement $k^-\colon S^-\inertto S$ (\lk{definition.7.1.3}{Definition\nobreakspace 7.1.3\null }, \lk{construction.7.1.5}{Construction\nobreakspace 7.1.5\null }, \lk{construction.7.1.7}{Construction\nobreakspace 7.1.7\null }).
Then the hole $e$ lies in $\Gen_n(S)$ and is the unique element of $\im(\Gen_n(u))$ (so $S^-=S^{-\{e\}}$), we have $k^-r\simeq u\iota_A$, the composite $t\iota_A\colon A_{<n}\to X$ is inert, and both squares
\[
  \dg{75}{75.4304pt}{28.25813pt}{32.1334pt}
  \qquad\text{and}\qquad
  \dg{76}{151.73895pt}{31.10307pt}{33.34245pt}
\]
are pushouts in $\Catn{n}$ with all corners in $\Free_n$ and all arrows inert, realized by computad pushouts
\[
  \subst(\xi)\;\simeq\;S^-\mathop{\amalg}_{A_{<n}}X\;\simeq\;\Free\bigl(\Gen(S^-)\mathop{\amalg}_{\Gen(A_{<n})}\Gen(X)\bigr).
\]
\end{proposition}
\begin{proof}[prf:mocc-substitution-context]
Since $u\colon A\inertto S$ is inert, it realizes a computad map $\Gen(u)\colon\Gen(A)\to\Gen(S)$ (\lk{theorem.2.6.2}{Theorem\nobreakspace 2.6.2\null }).
By \lk{definition.3.3.1}{Definition\nobreakspace 3.3.1\null } and \lk{section*.192}{Lemma\nobreakspace 2.4.21\null \nobreakspace\textup{{\textup  {(ii)}}\null }}, the unique top generator $a\in\Gen_n(A)$ maps under $\Gen_n(u)$ to $e=u(a)\in\Gen_n(S)$, so $e$ is a generating $n$-cell of $S$ and the unique element of $\im(\Gen_n(u))$, giving $S^-=S^{-\{e\}}$.
By \lk{lemma.3.4.3}{Lemma\nobreakspace 3.4.3\null }, $\Gen_n(S)$ is finite and discrete, so removing $e$ yields $k^-r\simeq u\iota_A$ and a computad pushout $\Gen(S)\simeq\Gen(S^-)\amalg_{\Gen(A_{<n})}\Gen(A)$ in $\Cpd_n$.
Because $\Free$ preserves colimits (\lk{lemma.2.1.7}{Lemma\nobreakspace 2.1.7\null }) and realizes $\Gen(A_{<n})\to\Gen(A)$ as $\iota_A\colon A_{<n}\inertto A$ (\lk{corollary.2.4.1}{Corollary\nobreakspace 2.4.1\null }), we obtain the first pushout square $S\simeq S^-\amalg_{A_{<n}}A$ in $\Catn{n}$ with all arrows inert (\lk{theorem.2.6.2}{Theorem\nobreakspace 2.6.2\null }).
Pasting with the defining pushout $\subst(\xi)=S\amalg_A X$ (\cite[{Proposition~7.6.2.40, \href{https://kerodon.net/tag/03FZ}{Tag\nobreakspace 03FZ}}]{Lur18}) yields the second pushout square $\subst(\xi)\simeq S^-\amalg_{A_{<n}}X$ along $t\iota_A$.

Since $A$ is an $n$-atom, \lk{definition.3.3.1}{Definition\nobreakspace 3.3.1\null } and \lk{corollary.2.3.24}{Corollary\nobreakspace 2.3.24\null } identify $\iota_A\colon A_{<n}\inertto A$ with the inert boundary-profile inclusion $j_{\partial A}\colon\partial A\inertto A$ (\lk{definition.3.1.10}{Definition\nobreakspace 3.1.10\null }, \lk{section*.88}{Proposition\nobreakspace 1.2.15\null \nobreakspace\textup{{\textup  {(vi)}}\null }}).
By functoriality of boundary profiles (\lk{definition.3.1.10}{Definition\nobreakspace 3.1.10\null }), $t\iota_A\simeq j_{\partial X}\circ\partial t$, where $j_{\partial X}\colon\partial X\inertto X$ is inert and $\partial t\colon\partial A\xrightarrow{\simeq}\partial X$ is an equivalence.
Thus $t\iota_A$ is inert and realizes a computad map (\lk{theorem.2.6.2}{Theorem\nobreakspace 2.6.2\null }).
Applying $\Free$ to the computad span $\Gen(S^-)\leftarrow\Gen(A_{<n})\to\Gen(X)$ gives the displayed pushout equivalence (\lk{lemma.2.1.7}{Lemma\nobreakspace 2.1.7\null }).
Hence $v_\xi$ and $j_\xi k^-$ are inert (\lk{theorem.2.6.2}{Theorem\nobreakspace 2.6.2\null }).
\end{proof}

\begin{corollary}[Top generators of a substitution]
\label{cor:mocc-substitution-generators}
For every substitution span $\xi=(S\xleftarrow{u}A\xrightarrow{t}X)\in\SubSpan_n$ with hole $e=u(a)$,
\[
  \Gen_n\bigl(\subst(\xi)\bigr)\;\simeq\;\bigl(\Gen_n(S)\setminus\{e\}\bigr)\amalg\Gen_n(X).
\]
\end{corollary}
\begin{proof}[prf:mocc-substitution-generators]
Since $\Gen_n(A_{<n})\simeq\varnothing$, applying $\Gen_n$ to the computad pushout of \lk{proposition.7.1.8}{Proposition\nobreakspace 7.1.8\null } via \lk{lemma.2.1.7}{Lemma\nobreakspace 2.1.7\null } yields the equivalence.
\end{proof}

\begin{proposition}[Substitution is a functor to $\Mol_n$ preserving boundary profiles]
\label{prop:mocc-substitution-functor}
For every substitution span $\xi=(S\xleftarrow{u}A\xrightarrow{t}X)\in\SubSpan_n$ with hole $e=u(a)$ and marks $s\colon c_n\actto S$ and $x\colon c_n\actto X$:
\begin{enumerate}[label=\textup{(\roman*)}]
  \item\ilb{item:mocc-substitution-context-produces-molecular-active-map} The pair $(\subst(\xi),j_\xi(s))$ lies in $\Mol_n$, and $j_\xi\colon S\actto\subst(\xi)$ is a morphism in $\Mol_n$.
  The substitution functor takes values in $\Mol_n$.
  \item\ilb{item:mocc-substitution-context-preserves-boundary-profiles} The morphism $j_\xi$ induces an equivalence of profiles $\partial S\xrightarrow{\simeq}\partial\subst(\xi)$ in $\partial\Mol_n$.
  \item\ilb{item:mocc-substitution-context-agreement-substituted-mark} The pushout homotopy $j_\xi u\simeq v_\xi t$, evaluated at $a$, is a path $j_\xi(e)\simeq v_\xi(x)$ in $\Map(c_n,\subst(\xi))$.
  \item\ilb{item:mocc-substitution-functor-section}
    Trivial spans (\lk{definition.7.1.6}{Definition\nobreakspace 7.1.6\null }) define a functor $\eta\colon\Mol_n\to\SubSpan_n$ such that $\ins\circ\eta\simeq\id_{\Mol_n}\simeq\subst\circ\eta$.
\end{enumerate}
\end{proposition}
\begin{proof}[prf:mocc-substitution-functor]
\emph{Assertion~\lk{section*.634}{\textup{{\textup  {(i)}}\null }}.}
Because $t\colon A\actto X$ is active, its cobase change $j_\xi\colon S\actto\subst(\xi)$ is active (\lk{section*.83}{Proposition\nobreakspace 1.2.15\null \nobreakspace\textup{{\textup  {(i)}}\null }}), so $j_\xi(s)\colon c_n\actto\subst(\xi)$ is active (\lk{section*.84}{Proposition\nobreakspace 1.2.15\null \nobreakspace\textup{{\textup  {(ii)}}\null }}) and $\subst(\xi)\in\Free_n$ by \lk{proposition.7.1.8}{Proposition\nobreakspace 7.1.8\null }.
Hence $(\subst(\xi),j_\xi(s))\in\Mol_n$, $j_\xi$ is a morphism in $\Mol_n$, and $\subst\colon\SubSpan_n\to\Mol_n$ (\lk{construction.7.1.5}{Construction\nobreakspace 7.1.5\null }).

\emph{Assertion~\lk{section*.635}{\textup{{\textup  {(ii)}}\null }}.}
Since $\partial S\in\Catn{n-1}$ (\lk{definition.3.1.10}{Definition\nobreakspace 3.1.10\null }), the inert boundary-profile inclusion $\partial S\inertto S$ factors through $S_{\leq n-1}\inertto S$ (\lk{corollary.2.4.1}{Corollary\nobreakspace 2.4.1\null }) and therefore through $k^-\colon S^-\inertto S$.
Composing with $j_\xi k^-\colon S^-\inertto\subst(\xi)$ gives an inert functor $\partial S\inertto\subst(\xi)$ factoring $j_\xi(s)|_{\partial c_n}$ through the active boundary map $\partial c_n\actto\partial S$.
By uniqueness of supports (\lk{section*.88}{Proposition\nobreakspace 1.2.15\null \nobreakspace\textup{{\textup  {(vi)}}\null }}), $\partial(j_\xi)\colon\partial S\xrightarrow{\simeq}\partial\subst(\xi)$ is an equivalence in $\partial\Mol_n$.

\emph{Assertion~\lk{section*.636}{\textup{{\textup  {(iii)}}\null }}.}
Evaluating the pushout homotopy $j_\xi u\simeq v_\xi t$ at $a$ gives $j_\xi(e)=j_\xi u(a)\simeq v_\xi t(a)\simeq v_\xi(x)$.

\emph{Assertion~\lk{section*.637}{\textup{{\textup  {(iv)}}\null }}.}
For $X\in\Mol_n$, the counit $\varepsilon_X\colon\At(\partial X)\to X$ induces an equivalence on profiles by the triangle identity and the equivalence of the unit at $\partial X$ (\lk{theorem.3.3.3}{Theorem\nobreakspace 3.3.3\null }).
Hence $\eta$ takes values in $\SubSpan_n$ and gives $\ins\circ\eta\simeq\id_{\Mol_n}$ and $\subst\circ\eta\simeq\id_{\Mol_n}$ by its construction.
\end{proof}

\begin{construction}[Nested substitution]
\label{con:mocc-nested-substitution}
Let $(\xi_2,\xi_1)$ lie in $\SubSpan_n\times_{\ins,\Mol_n,\subst}\SubSpan_n$, where
\[
  \xi_1=\bigl(S_1\xleftarrow{\ u_1\ }A_1\xrightarrow{\ t_1\ }X\bigr)
  \qquad\text{and}\qquad
  \xi_2=\bigl(S_2\xleftarrow{\ u_2\ }A_2\xrightarrow{\ t_2\ }\subst(\xi_1)\bigr).
\]
Let $t_2'\colon A_2\to S_1$ be the unique morphism in $\Mol_n$ adjoint via $\At\dashv\partial$ to $\partial A_2\xrightarrow{\simeq}\partial\subst(\xi_1)\xleftarrow{\simeq}\partial S_1$ (\lk{section*.635}{Proposition\nobreakspace 7.1.10\null \nobreakspace\textup{{\textup  {(ii)}}\null }}, \lk{theorem.3.3.3}{Theorem\nobreakspace 3.3.3\null }), and let $v\colon S_1\inertto S_2\amalg_{A_2}S_1$ be the pushout leg of the substitution span $(S_2\xleftarrow{u_2}A_2\xrightarrow{t_2'}S_1)$.
Define the span
\[
  m(\xi_2,\xi_1):=\bigl(S_2\mathop{\amalg}_{A_2}S_1\xleftarrow{\ vu_1\ }A_1\xrightarrow{\ t_1\ }X\bigr),
\]
functorial on morphisms of $\SubSpan_n\times_{\ins,\Mol_n,\subst}\SubSpan_n$ by pushout functoriality.
\end{construction}

\begin{proposition}[Associativity and commutativity of substitution]
\label{prop:mocc-substitution-associative}
\begin{enumerate}[label=\textup{(\roman*)}]
  \item\ilb{item:mocc-substitution-associative-associativity-successive-substitutions} For every $(\xi_2,\xi_1)\in\SubSpan_n\times_{\ins,\Mol_n,\subst}\SubSpan_n$ (\lk{construction.7.1.11}{Construction\nobreakspace 7.1.11\null }), the span $m(\xi_2,\xi_1)$ lies in $\SubSpan_n$, defining a functor $m\colon\SubSpan_n\times_{\ins,\Mol_n,\subst}\SubSpan_n\to\SubSpan_n$, and we have $\subst(m(\xi_2,\xi_1))\simeq\subst(\xi_2)$ in $\Mol_n$.
  \item\ilb{item:mocc-substitution-associative-simultaneous-several-generators} Let $(S,s)\in\Mol_n$, let $J\subseteq\Gen_n(S)$ be a subset of top generators with atomic supports $u_e\colon A_e\inertto S$ ($e\in J$), and for each $e\in J$ let $t_e\colon A_e\actto X_e$ be a morphism in $\Mol_n$ inducing $\partial A_e\xrightarrow{\simeq}\partial X_e$.
  With $S^{-J}\in\Free_n$ as in \lk{construction.7.1.7}{Construction\nobreakspace 7.1.7\null }, let $j_J$ be the map
  \[
    S\;\simeq\;S^{-J}\mathop{\amalg}_{\coprod_{e\in J}A_{e,<n}}\coprod_{e\in J}A_e
    \xrightarrow{\ \id\,\amalg\,\coprod_{e}t_e\ }
    S^{-J}\mathop{\amalg}_{\coprod_{e\in J}A_{e,<n}}\coprod_{e\in J}X_e=:W.
  \]
  For every ordering $e_1<\cdots<e_r$ of $J$, the iterated substitution of $X_{e_1},\dots,X_{e_r}$ into $S$ is equivalent in $\Mol_n$, by the map induced by the pushout legs, to $(W,j_J(s))$, whose underlying computad is $\Gen(S^{-J})\amalg_{(\coprod_{e\in J}\Gen(A_{e,<n}))}\coprod_{e\in J}\Gen(X_e)$.
\end{enumerate}
\end{proposition}
\begin{proof}[prf:mocc-substitution-associative]
\emph{Assertion~\lk{section*.639}{\textup{{\textup  {(i)}}\null }}.}
Since $A_2$ is an atom, $\At\dashv\partial$ identifies morphisms $A_2\to Y$ in $\Mol_n$ with morphisms $\partial A_2\to\partial Y$, naturally in $Y$ (\lk{theorem.3.3.3}{Theorem\nobreakspace 3.3.3\null }).
Hence $t_2\simeq j_{\xi_1}t_2'$ in $\Mol_n$, and $\partial t_2'\simeq(\partial j_{\xi_1})^{-1}\partial t_2$ is an equivalence (\lk{section*.635}{Proposition\nobreakspace 7.1.10\null \nobreakspace\textup{{\textup  {(ii)}}\null }}, \lk{definition.7.1.2}{Definition\nobreakspace 7.1.2\null }).
Thus $(S_2\xleftarrow{u_2}A_2\xrightarrow{t_2'}S_1)$ is a substitution span, and $S_2\amalg_{A_2}S_1$ is a molecule marked from $S_2$ (\lk{section*.634}{Proposition\nobreakspace 7.1.10\null \nobreakspace\textup{{\textup  {(i)}}\null }}).
Its pushout leg $v\colon S_1\inertto S_2\amalg_{A_2}S_1$ is inert (\lk{proposition.7.1.8}{Proposition\nobreakspace 7.1.8\null }), so $vu_1$ is inert and $m(\xi_2,\xi_1)\in\SubSpan_n$.
Both $\subst(m(\xi_2,\xi_1))$ and $\subst(\xi_2)$ compute the colimit of $S_2\xleftarrow{u_2}A_2\xrightarrow{t_2'}S_1\xleftarrow{u_1}A_1\xrightarrow{t_1}X$, marked by the image of the mark of $S_2$.

\emph{Assertion~\lk{section*.640}{\textup{{\textup  {(ii)}}\null }}.}
We replace the atoms $A_e$ by the molecules $X_e$ one at a time over the fixed complement $S^{-J}$.
For $I\subseteq J$, put $Y_e^I:=X_e$ if $e\in I$, put $Y_e^I:=A_e$ if $e\in J\setminus I$, and let
\[
  P_I:=S^{-J}\mathop{\amalg}_{\coprod_{e\in J}A_{e,<n}}\coprod_{e\in J}Y_e^I
\]
be formed along $t_e\iota_{A_e}$ for $e\in I$ and along $\iota_{A_e}$ for $e\in J\setminus I$.
These maps are inert (\lk{proposition.7.1.8}{Proposition\nobreakspace 7.1.8\null }, \lk{corollary.2.4.1}{Corollary\nobreakspace 2.4.1\null }), so $P_I$ is realized by the pushout of the underlying computads and its legs are inert (\lk{theorem.2.6.2}{Theorem\nobreakspace 2.6.2\null }, \lk{lemma.2.1.7}{Lemma\nobreakspace 2.1.7\null }).
Since $\Gen_n(A_{e,<n})=\varnothing$, we have
\[
  \Gen_n(P_I)\;\simeq\;\bigl(\Gen_n(S)\setminus J\bigr)\amalg\coprod_{e\in I}\Gen_n(X_e)\amalg\coprod_{e\in J\setminus I}\Gen_n(A_e).
\]
The inclusion of $S^{-J}$ and the supports $u_e$ induce a computad map $\Gen(P_\varnothing)\to\Gen(S)$.
It is an equivalence on $n$-generators, and on $(n-1)$-truncations because every $\iota_{A_e}$ is one, so $P_\varnothing\simeq S$ (\lk{definition.2.1.2}{Definition\nobreakspace 2.1.2\null }).
Thus $W=P_J$, and $j_J$ is the map $P_\varnothing\to P_J$ induced by the frames $t_e$.

Let $I\subsetneq J$ and $e\in J\setminus I$, and suppose that $P_I$ is a molecule with the image of $s$ as its mark.
The inert leg $A_e\inertto P_I$ supports the generator $e$.
By pushout pasting (\cite[{Proposition~7.6.2.40, \href{https://kerodon.net/tag/03FZ}{Tag\nobreakspace 03FZ}}]{Lur18}), the square
\[
  \dg{77}{81.40186pt}{27.49847pt}{25.68047pt}
\]
is a pushout.
Hence $P_{I\cup\{e\}}=P_I\circ_eX_e$, and it is a molecule with the image of $s$ as its mark (\lk{section*.634}{Proposition\nobreakspace 7.1.10\null \nobreakspace\textup{{\textup  {(i)}}\null }}).
For every $f\in J\setminus(I\cup\{e\})$, the map $P_I\to P_{I\cup\{e\}}$ carries the leg of $A_f$ to the leg of $A_f$, so the support of the generator $f$ is again this leg.
Since $J$ is finite (\lk{lemma.3.4.3}{Lemma\nobreakspace 3.4.3\null }), it follows that for every ordering of $J$, the iterated substitution starting from $P_\varnothing\simeq S$ is $(P_J,j_J(s))=(W,j_J(s))$.
\end{proof}

\subsection{Substitution cuts}
\label{sec:mocc-cut}

\begin{notation}[Arrow spaces]
\label{not:mocc-arrow-spaces}
For an $\infty$-category $\cC$ and $z\in\cC$, write (with $\cC_1$ as in \lk{notation.1.1.2}{Notation\nobreakspace 1.1.2\null })
\[
  \operatorname{Ar}^{\simeq}(\cC):=\cC_1=\Fun([1],\cC)^{\simeq},
  \qquad
  \operatorname{Ar}^{\simeq}(\cC)_z:=
  \fib_z\bigl(\ev_0\colon\operatorname{Ar}^{\simeq}(\cC)\to\cC^{\simeq}\bigr).
\]
\end{notation}

\begin{notation}[Composable pairs of molecules]
\label{not:mocc-composable-pairs}
For $0\leq i<n$, write $\cD_i:=\Mol_n\times_{\Mol_i}\Mol_n$ (formed along $\partial_i^+$ and $\partial_i^-$) with left fibration $\circ_i\colon\cD_i\to\Mol_n$ (\lk{section*.277}{Theorem\nobreakspace 3.2.3\null \nobreakspace\textup{{\textup  {(iii)}}\null }}).
Write $\cD_i^{\SubSpan}:=\SubSpan_n\times_{\Mol_i}\Mol_n$ (formed along $\partial_i^+\subst$ and $\partial_i^-$) and $\cD_i'^{\SubSpan}:=\Mol_n\times_{\Mol_i}\SubSpan_n$ (formed along $\partial_i^+$ and $\partial_i^-\subst$).
\end{notation}

\begin{construction}[Extending the host of a substitution span]
\label{con:mocc-host-extension}
Fix $0\leq i<n$, and use the composable-pair categories $\cD_i$, $\cD_i^{\SubSpan}$, and $\cD_i'^{\SubSpan}$ of \lk{notation.7.1.14}{Notation\nobreakspace 7.1.14\null }.
For every $(S_1,S_2)\in\cD_i$, write $k_1\colon S_1\inertto S_2\circ_i S_1$ and $k_2\colon S_2\inertto S_2\circ_i S_1$ for the inert pushout legs of $S_2\circ_i S_1$ (\lk{section*.277}{Theorem\nobreakspace 3.2.3\null \nobreakspace\textup{{\textup  {(iii)}}\null }}).
Define the \emph{host-extension functors}
\begin{equations*}[rL]
  \operatorname{ext}_i^{\mathrm{post}}&\colon\SubSpan_n\mathop{\times}_{\host,\Mol_n,\pr_1}\cD_i\longrightarrow\SubSpan_n,\\
  &(\xi_1,S_2)\longmapsto\bigl(S_2\circ_i S_1\xleftarrow{\ k_1 u_1\ }A\xrightarrow{\ t\ }X\bigr),\\[2pt]
  \operatorname{ext}_i^{\mathrm{pre}}&\colon\cD_i\mathop{\times}_{\pr_2,\Mol_n,\host}\SubSpan_n\longrightarrow\SubSpan_n,\\
  &(S_1,\xi_2)\longmapsto\bigl(S_2\circ_i S_1\xleftarrow{\ k_2 u_2\ }A\xrightarrow{\ t\ }X\bigr),
\end{equations*}
where $\xi_1=(S_1\xleftarrow{u_1}A\xrightarrow{t}X)$ and $\xi_2=(S_2\xleftarrow{u_2}A\xrightarrow{t}X)$.
\end{construction}

\begin{lemma}[Substitution and binary composites]
\label{lem:mocc-substitution-composite}
Use the composable-pair categories of \lk{notation.7.1.14}{Notation\nobreakspace 7.1.14\null } and the host-extension functors $\operatorname{ext}_i^{\mathrm{post}}$ and $\operatorname{ext}_i^{\mathrm{pre}}$ of \lk{construction.7.1.15}{Construction\nobreakspace 7.1.15\null }.
\begin{enumerate}[label=\textup{(\roman*)}]
  \item\ilb{item:mocc-substitution-composite-compatibility-binary-gluing-data} For every $0\leq i<n$, the natural equivalence $\partial_i^+(j)\colon\partial_i^+\host\xrightarrow{\simeq}\partial_i^+\subst$ (\lk{section*.635}{Proposition\nobreakspace 7.1.10\null \nobreakspace\textup{{\textup  {(ii)}}\null }}) identifies $\cD_i^{\SubSpan}\simeq\SubSpan_n\times_{\host,\Mol_n,\pr_1}\cD_i$, and $\partial_i^-(j)\colon\partial_i^-\host\xrightarrow{\simeq}\partial_i^-\subst$ identifies $\cD_i'^{\SubSpan}\simeq\cD_i\times_{\pr_2,\Mol_n,\host}\SubSpan_n$.
  Under these identifications, $\operatorname{ext}_i^{\mathrm{post}}\colon\cD_i^{\SubSpan}\to\SubSpan_n$ and $\operatorname{ext}_i^{\mathrm{pre}}\colon\cD_i'^{\SubSpan}\to\SubSpan_n$ satisfy natural equivalences
  \begin{equations*}[rL]
    \subst\circ\operatorname{ext}_i^{\mathrm{post}}&\;\simeq\;\circ_i\circ(\subst\times_{\Mol_i}\id_{\Mol_n})\colon\cD_i^{\SubSpan}\longrightarrow\Mol_n,\\
    \subst\circ\operatorname{ext}_i^{\mathrm{pre}}&\;\simeq\;\circ_i\circ(\id_{\Mol_n}\times_{\Mol_i}\subst)\colon\cD_i'^{\SubSpan}\longrightarrow\Mol_n.
  \end{equations*}
  \item\ilb{item:mocc-substitution-composite-decomposition-non-atomic-contexts} Every $\xi=(S\xleftarrow{u}A\xrightarrow{t}X)\in\SubSpan_n$ whose host $S$ is not an $n$-atom is equivalent to $\operatorname{ext}_i^{\mathrm{post}}(\xi_1,S_2)$ or $\operatorname{ext}_i^{\mathrm{pre}}(S_1,\xi_2)$ for some $0\leq i<n$, where $S_1$ and $S_2$ admit inductive expressions (\lk{theorem.3.3.7}{Theorem\nobreakspace 3.3.7\null }) with strictly fewer binary compositions than $S$.
\end{enumerate}
\end{lemma}
\begin{proof}[prf:mocc-substitution-composite]
\emph{Assertion~\lk{section*.642}{\textup{{\textup  {(i)}}\null }}.}
The two fibre-product identifications follow from \lk{section*.635}{Proposition\nobreakspace 7.1.10\null \nobreakspace\textup{{\textup  {(ii)}}\null }}.
Since the pushout leg $k_1\colon S_1\inertto S_2\circ_i S_1$ is inert and natural on $\cD_i$ (\lk{section*.277}{Theorem\nobreakspace 3.2.3\null \nobreakspace\textup{{\textup  {(iii)}}\null }}), $k_1 u_1$ is inert and $\operatorname{ext}_i^{\mathrm{post}}$ lands in $\SubSpan_n$.
Write $R:=\partial_i^+ S_1\simeq\partial_i^+\subst(\xi_1)\simeq\partial_i^- S_2$, with inert face inclusion $\iota_i^+\colon R\inertto S_1$ (\lk{definition.3.1.10}{Definition\nobreakspace 3.1.10\null }).
The face inclusion $R\inertto\subst(\xi_1)$ is $j_{\xi_1}\iota_i^+$ (\lk{section*.635}{Proposition\nobreakspace 7.1.10\null \nobreakspace\textup{{\textup  {(ii)}}\null }}), so both $\subst(\operatorname{ext}_i^{\mathrm{post}}(\xi_1,S_2))$ and $S_2\circ_i\subst(\xi_1)$ naturally compute the colimit of $X\xleftarrow{t}A\xrightarrow{u_1}S_1\xleftarrow{\iota_i^+}R\to S_2$.
The marks agree, because $j_{\operatorname{ext}_i^{\mathrm{post}}(\xi_1,S_2)}\simeq j_{\xi_1}\amalg_R\id_{S_2}$ carries the mark of $S_2\circ_i S_1$ to that of $S_2\circ_i\subst(\xi_1)$ (\lk{definition.3.2.4}{Definition\nobreakspace 3.2.4\null }).
For $\operatorname{ext}_i^{\mathrm{pre}}$, replacing $(S_1,k_1,\partial_i^+)$ with $(S_2,k_2,\partial_i^-)$ gives the second natural equivalence by the same colimit comparison on $S_1\leftarrow R\to S_2\xleftarrow{u_2}A\xrightarrow{t}X$.

\emph{Assertion~\lk{section*.643}{\textup{{\textup  {(ii)}}\null }}.}
Because $S$ has a generating $n$-cell $e=u(a)$ (\lk{proposition.7.1.8}{Proposition\nobreakspace 7.1.8\null }), it is not an identity molecule (\lk{proposition.3.2.5}{Proposition\nobreakspace 3.2.5\null }).
If $S$ is not an $n$-atom, a minimal inductive expression (\lk{theorem.3.3.7}{Theorem\nobreakspace 3.3.7\null }) ends with $S\simeq S_2\circ_i S_1$ ($0\leq i<n$), where $S_1$ and $S_2$ have strictly fewer binary compositions.
By \lk{lemma.3.4.2}{Lemma\nobreakspace 3.4.2\null }, the legs $k_1$ and $k_2$ induce an equivalence $\Gen_n(S_1)\amalg\Gen_n(S_2)\xrightarrow{\simeq}\Gen_n(S)$.
Hence $e$ is the image either of a generator $e_1\in\Gen_n(S_1)$ with support $u_1\colon A_1\inertto S_1$ or of a generator $e_2\in\Gen_n(S_2)$ with support $u_2\colon A_2\inertto S_2$, and these supports are atomic (\lk{proposition.3.3.4}{Proposition\nobreakspace 3.3.4\null }).
In the first case, both $u$ and $k_1 u_1$ support $e$, so \lk{section*.88}{Proposition\nobreakspace 1.2.15\null \nobreakspace\textup{{\textup  {(vi)}}\null }} identifies $(A,a,u)\simeq(A_1,a_1,k_1 u_1)$ and hence $\xi\simeq\operatorname{ext}_i^{\mathrm{post}}(\xi_1,S_2)$ with $\xi_1:=(S_1\xleftarrow{u_1}A\xrightarrow{t}X)$.
In the second case, both $u$ and $k_2 u_2$ support $e$, so \lk{section*.88}{Proposition\nobreakspace 1.2.15\null \nobreakspace\textup{{\textup  {(vi)}}\null }} identifies $(A,a,u)\simeq(A_2,a_2,k_2 u_2)$ and hence $\xi\simeq\operatorname{ext}_i^{\mathrm{pre}}(S_1,\xi_2)$ with $\xi_2:=(S_2\xleftarrow{u_2}A\xrightarrow{t}X)$.
\end{proof}

\begin{lemma}[Arrow-level criterion for left fibrations]
\label{lem:mocc-left-fibration-level-one}
Let $q\colon\cC\to\cC'$ be a functor of $\infty$-categories, with arrow spaces as in \lk{notation.7.1.13}{Notation\nobreakspace 7.1.13\null }.
The following are equivalent:
\begin{enumerate}[label=\textup{(\roman*)}]
  \item\ilb{item:mocc-left-fibration-level-one-resulting-functor} The functor $q$ is a left fibration of $\infty$-categories.
  \item\ilb{item:mocc-left-fibration-level-one-arrow-fibres} For every $z\in\cC$, the induced map $\operatorname{Ar}^{\simeq}(\cC)_z\to\operatorname{Ar}^{\simeq}(\cC')_{qz}$ is an equivalence.
  \item\ilb{item:mocc-left-fibration-level-one-simplicial-fibre-condition} For every $m\geq0$, the map $\Fun([m],\cC)^{\simeq}\to\cC^{\simeq}\times_{(\cC')^{\simeq}}\Fun([m],\cC')^{\simeq}$ induced by evaluation at $0\in[m]$ and $q$ is an equivalence.
\end{enumerate}
\end{lemma}
\begin{proof}[prf:mocc-left-fibration-level-one]
Let $G_\infty$ be the Segal nerve, so that $G_\infty(\cC)_m=\Fun([m],\cC)^{\simeq}$ (\lk{theorem.A.3.7}{Theorem\nobreakspace A.3.7\null }).

\emph{\lk{section*.646}{\textup{{\textup  {(ii)}}\null }}$\Leftrightarrow$\lk{section*.647}{\textup{{\textup  {(iii)}}\null }}.}
For $m=1$, the map of~\lk{section*.647}{\textup{{\textup  {(iii)}}\null }} is a map over $\cC^{\simeq}$, and its fibre at $z$ is the map of~\lk{section*.646}{\textup{{\textup  {(ii)}}\null }}.
Hence~\lk{section*.646}{\textup{{\textup  {(ii)}}\null }} says that the initial-vertex square of $G_\infty(q)$ is cartesian in degree~$1$.
Since Segal nerves are Segal spaces, this is equivalent to~\lk{section*.647}{\textup{{\textup  {(iii)}}\null }} by \lk{proposition.A.1.10}{Proposition\nobreakspace A.1.10\null }.

\emph{\lk{section*.645}{\textup{{\textup  {(i)}}\null }}$\Leftrightarrow$\lk{section*.647}{\textup{{\textup  {(iii)}}\null }}.}
Under $[m]^{\op}\cong[m]$, the initial-vertex squares of $G_\infty(q)$ are the last-vertex squares of $G_\infty(q^{\op})$.
Thus~\lk{section*.647}{\textup{{\textup  {(iii)}}\null }} says that $G_\infty(q^{\op})\in\mathrm{RFib}(X)$ for $X:=G_\infty((\cC')^{\op})$, in the notation of \lk{proposition.A.5.1}{Proposition\nobreakspace A.5.1\null }.
Since $G_\infty$ is fully faithful, the reflection unit of $X$ and the counit $G_\infty^{\mathrm L}G_\infty\to\id$ are equivalences.
Hence the equivalence $\mathrm{RFib}(X)\simeq\mathrm{RFib}((\cC')^{\op})$ of \lk{proposition.A.5.1}{Proposition\nobreakspace A.5.1\null } sends $G_\infty(q^{\op})$ to $q^{\op}$, and its inverse sends $q^{\op}$ to $G_\infty(q^{\op})$.
Therefore~\lk{section*.647}{\textup{{\textup  {(iii)}}\null }} holds if and only if $q^{\op}$ is a right fibration, that is, if and only if $q$ is a left fibration.
\end{proof}

\begin{definition}[Frame and atom categories]
\label{def:mocc-frame-categories}
Define the following four subcategories.
\begin{enumerate}[label=\textup{(\arabic*)}]
  \item\ilb{item:mocc-frame-categories-marked} Let $\operatorname{Fr}_n\hookrightarrow\Fun([1],\Mol_n)$ be the full subcategory on morphisms $t\colon(A,a)\to(Y,y)$ from an $n$-atom inducing an equivalence
  \[
    \partial t\colon\partial A\xrightarrow{\ \simeq\ }\partial Y.
  \]
  \item\ilb{item:mocc-frame-categories-unmarked} Let $\operatorname{Fr}_n^{\mathrm{unm}}\hookrightarrow\Fun([1],\Catn{n})$ be the subcategory on frames (\lk{definition.7.1.2}{Definition\nobreakspace 7.1.2\null }) and squares whose source arrow preserves the unique top generating cell (\lk{definition.3.3.1}{Definition\nobreakspace 3.3.1\null }, \lk{lemma.3.4.5}{Lemma\nobreakspace 3.4.5\null }).
  \item\ilb{item:mocc-frame-categories-category-marked-atoms} Let $\Mol_n^{\mathrm{at}}\hookrightarrow\Mol_n$ be the full subcategory of $n$-atoms.
  \item\ilb{item:mocc-frame-categories-category-unmarked-atoms} Let $\Catn{n}^{\mathrm{at}}\hookrightarrow\Catn{n}$ be the subcategory on the underlying categories of $n$-atoms and top-generator-preserving functors.
\end{enumerate}
\end{definition}

\begin{lemma}[The $\infty$-category of frames]
\label{lem:mocc-frames}
With frame and atom categories as in \lk{definition.7.1.18}{Definition\nobreakspace 7.1.18\null }:
\begin{enumerate}[label=\textup{(\roman*)}]
  \item\ilb{item:mocc-frames-target-evaluation-equivalence} Target evaluation $\ev_1\colon\operatorname{Fr}_n\xrightarrow{\simeq}\Mol_n$ is an equivalence of $\infty$-categories, with inverse sending $Y\in\Mol_n$ to the counit $\varepsilon_Y\colon\At(\partial Y)\to Y$ (\lk{theorem.3.3.3}{Theorem\nobreakspace 3.3.3\null }).
  \item\ilb{item:mocc-frames-forgetting-atomic-frame-marks-equivalence} Forgetting marks defines equivalences of $\infty$-categories $\Mol_n^{\mathrm{at}}\xrightarrow{\simeq}\Catn{n}^{\mathrm{at}}$ and $\operatorname{Fr}_n\xrightarrow{\simeq}\operatorname{Fr}_n^{\mathrm{unm}}$.
\end{enumerate}
\end{lemma}
\begin{proof}[prf:mocc-frames]
\emph{Assertion~\lk{section*.653}{\textup{{\textup  {(i)}}\null }}.}
Because $\At\colon\partial\Mol_n\hookrightarrow\Mol_n$ is fully faithful with essential image $\Mol_n^{\mathrm{at}}$ and right adjoint $\partial$ (\lk{theorem.3.3.3}{Theorem\nobreakspace 3.3.3\null }), the adjunction identifies the comma $\infty$-category $\Mol_n^{\mathrm{at}}\times_{\Mol_n}\Fun([1],\Mol_n)$ with $\Fun([1],\partial\Mol_n)\times_{\partial\Mol_n}\Mol_n$ over $\Mol_n$.
Restricting to morphisms whose profile map is an equivalence places $\operatorname{Fr}_n$ in the pullback square
\[
  \dg{78}{138.21492pt}{25.76385pt}{27.02628pt}
\]
where $\Fun([1],\partial\Mol_n)^{\mathrm{eq}}\hookrightarrow\Fun([1],\partial\Mol_n)$ is the full subcategory of equivalences.
Since the right vertical functor is an equivalence with inverse $B\mapsto\id_B$, so is $\ev_1\colon\operatorname{Fr}_n\xrightarrow{\simeq}\Mol_n$, with inverse $Y\mapsto\varepsilon_Y$.

\emph{Assertion~\lk{section*.654}{\textup{{\textup  {(ii)}}\null }}.}
Every equivalence $A\xrightarrow{\simeq}A'$ of underlying $n$-atoms is inert and therefore preserves the unique top generating cell (\lk{theorem.2.6.2}{Theorem\nobreakspace 2.6.2\null }), so $\Catn{n}^{\mathrm{at}}$ and $\operatorname{Fr}_n^{\mathrm{unm}}$ are well-defined subcategories.
For $(A,a),(A',a')\in\Mol_n^{\mathrm{at}}$, the slice mapping space $\Map_{\Mol_n}(A,A')$ is the fibre of $\ev_a\colon\Map_{\Catn{n}}(A,A')\to\Map_{\Catn{n}}(c_n,A')$ over $a'$ (\cite[{Corollary~4.6.8.18, \href{https://kerodon.net/tag/02R3}{Tag\nobreakspace 02R3}}]{Lur18}).
Because $\Gen_n(A')\simeq\ast$ (\lk{definition.3.3.1}{Definition\nobreakspace 3.3.1\null }) and
\[
  \gamma_{A',n}\colon\Gen_n(A')\longrightarrow\Map_{\Catn{n}}(c_n,A')
\]
is a monomorphism (\lk{section*.192}{Lemma\nobreakspace 2.4.21\null \nobreakspace\textup{{\textup  {(ii)}}\null }}), $\{a'\}\to\Map_{\Catn{n}}(c_n,A')$ is a monomorphism onto the component of $a'$.
Hence $\Map_{\Mol_n}(A,A')\to\Map_{\Catn{n}}(A,A')$ is a monomorphism onto the components preserving the unique top generator, proving $\Mol_n^{\mathrm{at}}\xrightarrow{\simeq}\Catn{n}^{\mathrm{at}}$.

For $t\colon(A,a)\to(Y,y)$ and $t'\colon(A',a')\to(Y',y')$ in $\operatorname{Fr}_n$, since $\ev_a\circ t^*\simeq\ev_y$, pullback cancellation (\cite[{Proposition~7.6.2.40, \href{https://kerodon.net/tag/03FZ}{Tag\nobreakspace 03FZ}}]{Lur18}) on the slice mapping-space squares makes the right square below cartesian, and pasting with the defining pullback of $\Map_{\Fun([1],\Mol_n)}(t,t')$ makes the outer rectangle cartesian:
\[
  \dg{79}{292.62006pt}{28.8705pt}{29.97855pt}
\]
Because $\Map_{\Mol_n}(A,A')\to\Map_{\Catn{n}}(A,A')$ is the monomorphism onto top-generator-preserving functors, the outer pullback gives $\Map_{\operatorname{Fr}_n}(t,t')\simeq\Map_{\operatorname{Fr}_n^{\mathrm{unm}}}(t,t')$.
Equipping each frame $t\colon A\to Y$ with the unique top generator $a$ of $A$ and the mark $t(a)$ on $Y$ gives essential surjectivity, proving $\operatorname{Fr}_n\xrightarrow{\simeq}\operatorname{Fr}_n^{\mathrm{unm}}$.
\end{proof}

\begin{theorem}[Substitution is a left fibration]
\label{thm:mocc-substitution-cut}
By \lk{convention.7.1.1}{Convention\nobreakspace 7.1.1\null }, $n\geq1$.
The substitution functor $\subst\colon\SubSpan_n\to\Mol_n$ is a left fibration, and $\eta\colon\Mol_n\to\SubSpan_n$ is fully faithful.
\end{theorem}
\begin{proof}[prf:mocc-substitution-cut]
\emph{Step~1: $\eta$ is fully faithful.}
Because $\Mol_n^{\mathrm{at}}\xrightarrow{\simeq}\Catn{n}^{\mathrm{at}}$ (\lk{section*.654}{Lemma\nobreakspace 7.1.19\null \nobreakspace\textup{{\textup  {(ii)}}\null }}) and every equivalence in $\Catn{n}$ between underlying $n$-atoms preserves the unique top generator (\lk{theorem.2.6.2}{Theorem\nobreakspace 2.6.2\null }), the diagonal $\Mol_n^{\mathrm{at}}\to\Mol_n^{\mathrm{at}}\times_{\Catn{n}}\Mol_n^{\mathrm{at}}$ is an equivalence.
By \lk{definition.7.1.4}{Definition\nobreakspace 7.1.4\null } and \lk{section*.649}{Definition\nobreakspace 7.1.18\null \nobreakspace\textup{{\textup  {(1)}}\null }}, a substitution span is an inert functor $u\colon A\inertto S$ between marked molecules with $A$ an $n$-atom, together with a marked frame $t\in\operatorname{Fr}_n$ with source $A$.
The inert functors $u$ that are equivalences form the diagonal $\Mol_n^{\mathrm{at}}\times_{\Catn{n}}\Mol_n^{\mathrm{at}}\simeq\Mol_n^{\mathrm{at}}$, so the full subcategory of $\SubSpan_n$ on spans with $u$ an equivalence identifies with $\Mol_n^{\mathrm{at}}\times_{\ev_0,\Mol_n}\operatorname{Fr}_n=\operatorname{Fr}_n$.
Target evaluation $\ev_1\colon\operatorname{Fr}_n\xrightarrow{\simeq}\Mol_n$ is an equivalence with inverse $X\mapsto\varepsilon_X$ (\lk{section*.653}{Lemma\nobreakspace 7.1.19\null \nobreakspace\textup{{\textup  {(i)}}\null }}), and under these identifications this inverse is $\eta$ (\lk{definition.7.1.6}{Definition\nobreakspace 7.1.6\null }); hence $\eta$ is fully faithful.

\emph{Step~2: the essential image of $\eta$ is closed under outgoing arrows.}
Let $a_X$ be the mark of $\At(\partial X)$.
If $(f_S,f_A,f_X)\colon\eta(X)\to\xi'=(S'\xleftarrow{u'}A'\xrightarrow{t'}X')$ is a morphism in $\SubSpan_n$, then $s'\simeq f_S(a_X)\simeq u'f_A(a_X)\simeq u'(a')$.
Since $(A',a',u')$ and $(S',s',\id_{S'})$ both support $s'$, \lk{section*.88}{Proposition\nobreakspace 1.2.15\null \nobreakspace\textup{{\textup  {(vi)}}\null }} makes $u'$ an equivalence of marked molecules, so $S'$ is an atom and $\xi'\simeq\eta(X')$.
Thus the essential image of $\eta$ is closed under outgoing arrows.

\emph{Step~3: $\subst$ is a left fibration.}
For every $\xi=(S\xleftarrow{u}A\xrightarrow{t}X)\in\SubSpan_n$, define
\[
  \Phi_\xi\colon\operatorname{Ar}^{\simeq}(\SubSpan_n)_\xi\longrightarrow\operatorname{Ar}^{\simeq}(\Mol_n)_{\subst(\xi)},
  \qquad f\longmapsto\subst(f).
\]
By \lk{lemma.7.1.17}{Lemma\nobreakspace 7.1.17\null }, it suffices to prove that $\Phi_\xi$ is an equivalence for every $\xi\in\SubSpan_n$.
We prove by induction on the least number $\beta(S)$ of binary compositions in an inductive expression for $S$ (\lk{theorem.3.3.7}{Theorem\nobreakspace 3.3.7\null }) that $\Phi_\xi$ is an equivalence for every $\xi\in\SubSpan_n$ with host $S$.

\emph{Base case: $S$ is an $n$-atom.}
Since $S$ is an $n$-atom, its unique top generator $e=u(a)$ is its mark $s$, so $(A,a,u)$ and $(S,s,\id_S)$ both support $s$; hence $u$ is an equivalence (\lk{section*.88}{Proposition\nobreakspace 1.2.15\null \nobreakspace\textup{{\textup  {(vi)}}\null }}) and $\xi\simeq\eta(X)$.
By Steps~1 and~2, $\eta_*\colon\operatorname{Ar}^{\simeq}(\Mol_n)_X\xrightarrow{\simeq}\operatorname{Ar}^{\simeq}(\SubSpan_n)_{\eta(X)}$ is an equivalence.
Since $\subst\circ\eta\simeq\id_{\Mol_n}$ (\lk{section*.637}{Proposition\nobreakspace 7.1.10\null \nobreakspace\textup{{\textup  {(iv)}}\null }}), $\Phi_{\eta(X)}$ is its inverse and hence an equivalence.

\emph{Inductive step.}
Suppose $S$ is not an $n$-atom.
By \lk{section*.643}{Lemma\nobreakspace 7.1.16\null \nobreakspace\textup{{\textup  {(ii)}}\null }}, there is $0\leq i<n$ such that $\xi\simeq\operatorname{ext}_i^{\mathrm{post}}(\xi_1,S_2)$ or $\xi\simeq\operatorname{ext}_i^{\mathrm{pre}}(S_1,\xi_2)$, where $S_1$ and $S_2$ have strictly smaller $\beta$ than $S$.
First suppose $\xi\simeq\operatorname{ext}_i^{\mathrm{post}}(\xi_1,S_2)$ with $\xi_1=(S_1\xleftarrow{u_1}A\xrightarrow{t}X)$.
Put $R:=\partial_i^+ S_1\simeq\partial_i^+\subst(\xi_1)\simeq\partial_i^- S_2$.
The natural equivalence $\subst\circ\operatorname{ext}_i^{\mathrm{post}}\simeq\circ_i\circ(\subst\times_{\Mol_i}\id_{\Mol_n})$ of \lk{section*.642}{Lemma\nobreakspace 7.1.16\null \nobreakspace\textup{{\textup  {(i)}}\null }} yields a commutative square
\[
  \dg{80}{210.85349pt}{28.62561pt}{28.62561pt}
\]
Here $\delta$ is an equivalence because $\circ_i\colon\cD_i\to\Mol_n$ is a left fibration (\lk{section*.277}{Theorem\nobreakspace 3.2.3\null \nobreakspace\textup{{\textup  {(iii)}}\null }}), and $\beta$ is the fibre product of $\Phi_{\xi_1}$ and $\id_{\operatorname{Ar}^{\simeq}(\Mol_n)_{S_2}}$ over $\operatorname{Ar}^{\simeq}(\Mol_i)_R$, hence an equivalence by the induction hypothesis.
It remains to show that $\alpha$ is an equivalence.

By \lk{section*.642}{Lemma\nobreakspace 7.1.16\null \nobreakspace\textup{{\textup  {(i)}}\null }} and composition descent (\lk{section*.277}{Theorem\nobreakspace 3.2.3\null \nobreakspace\textup{{\textup  {(iii)}}\null }}), both $\operatorname{Ar}^{\simeq}(\cD_i^{\SubSpan})_{(\xi_1,S_2)}$ and $\operatorname{Ar}^{\simeq}(\SubSpan_n)_\xi$ project compatibly with $\alpha$ to
\[
  \operatorname{Ar}^{\simeq}(\cD_i)_{(S_1,S_2)}\times\operatorname{Ar}^{\simeq}(\operatorname{Fr}_n)_t.
\]
It suffices to show that $\alpha$ induces an equivalence on fibres over every point $(f_1,f_2,f_A)$ of this product.
Let $(f_1,f_2,f_A)$ be such a point, and write $f_S=f_2\circ_i f_1\colon S\to S'=S_2'\circ_i S_1'$ and $k'_1\colon S'_1\inertto S'$ for the target pushout leg.
By \lk{definition.7.1.3}{Definition\nobreakspace 7.1.3\null }, the only remaining datum in the codomain of $\alpha$ is the outer commutative square below with inert bottom arrow $u'$, and the fibre of $\alpha$ over it is the space of inert diagonal fillers:
\[
  \dg{81}{72.3768pt}{27.12836pt}{29.21954pt}
\]
Since $f_A$ is active (\lk{section*.86}{Proposition\nobreakspace 1.2.15\null \nobreakspace\textup{{\textup  {(iv)}}\null }}) and $k'_1$ is inert, the space of fillers is contractible by \lk{proposition.1.2.15}{Proposition\nobreakspace 1.2.15\null }, and right cancellation (\lk{section*.86}{Proposition\nobreakspace 1.2.15\null \nobreakspace\textup{{\textup  {(iv)}}\null }}) makes the lifted leg $A'\to S'_1$ inert.
Thus $\alpha$ has contractible fibres and is an equivalence; by two-out-of-three, so is $\Phi_\xi$.

Now suppose $\xi\simeq\operatorname{ext}_i^{\mathrm{pre}}(S_1,\xi_2)$ with $\xi_2=(S_2\xleftarrow{u_2}A\xrightarrow{t}X)$, and put $R:=\partial_i^+S_1\simeq\partial_i^-\subst(\xi_2)\simeq\partial_i^-S_2$.
Using $\subst\circ\operatorname{ext}_i^{\mathrm{pre}}\simeq\circ_i\circ(\id_{\Mol_n}\times_{\Mol_i}\subst)$ (\lk{section*.642}{Lemma\nobreakspace 7.1.16\null \nobreakspace\textup{{\textup  {(i)}}\null }}), the square comparing $\operatorname{Ar}^{\simeq}(\cD_i'^{\SubSpan})_{(S_1,\xi_2)}$ and $\operatorname{Ar}^{\simeq}(\SubSpan_n)_\xi$ over $\operatorname{Ar}^{\simeq}(\cD_i)_{(S_1,\subst(\xi_2))}$ and $\operatorname{Ar}^{\simeq}(\Mol_n)_{\subst(\xi)}$ has bottom equivalence from the left fibration $\circ_i$ and left equivalence $\id_{\operatorname{Ar}^{\simeq}(\Mol_n)_{S_1}}\times_{\operatorname{Ar}^{\simeq}(\Mol_i)_R}\Phi_{\xi_2}$ by the induction hypothesis.
Let $(f_1,f_2,f_A)$ be a point of $\operatorname{Ar}^{\simeq}(\cD_i)_{(S_1,S_2)}\times\operatorname{Ar}^{\simeq}(\operatorname{Fr}_n)_t$, and write $k'_2\colon S'_2\inertto S'=S'_2\circ_iS'_1$ for the target pushout leg.
Over it, a point in the codomain of the top horizontal map consists of an inert functor $u'\colon A'\inertto S'$ and a homotopy $k'_2f_2u_2\simeq u'f_A$.
The fibre over this point is the space of inert diagonal fillers for $A\xrightarrow{f_2 u_2}S'_2\xinertto[k'_2]S'$ against $A\xactto[f_A]A'\xinertto[u']S'$, which is contractible by \lk{proposition.1.2.15}{Proposition\nobreakspace 1.2.15\null } and right cancellation (\lk{section*.86}{Proposition\nobreakspace 1.2.15\null \nobreakspace\textup{{\textup  {(iv)}}\null }}).
Hence the top horizontal map is an equivalence, and by two-out-of-three, so is $\Phi_\xi$.
\end{proof}

\subsection{Occurrences and the \texorpdfstring{$\infty$-category $\Mol_n^+$}{infinity-category Mol\_n\^{}+}}
\label{sec:mocc-staircase}

Staircase recognition uses the comparison in \lk{section.A.2}{Section\nobreakspace A.2\null }. Its model inputs are listed in \lk{section.A.14}{Section\nobreakspace A.14\null }.

\begin{definition}[Occurrences in a molecule]
\label{def:mocc-occurrences}
For $(Y,q)\in\Mol_n$, define its \emph{space of occurrences} as the homotopy fibre of $\subst^{\simeq}\colon\SubSpan_n^{\simeq}\to\Mol_n^{\simeq}$ over $Y$:
\[
  \Occ(Y):=\fib_Y\bigl(\subst^{\simeq}\colon\SubSpan_n^{\simeq}\longrightarrow\Mol_n^{\simeq}\bigr).
\]
Write a point of $\Occ(Y)$ as $(\xi,\theta)$, where $\xi=(S\xleftarrow{u}A\xrightarrow{t}X)\in\SubSpan_n$ and $\theta\colon\subst(\xi)\xrightarrow{\simeq}Y$ in $\Mol_n$, and let $x$ be the mark of $X=\ins(\xi)$ (\lk{construction.7.1.5}{Construction\nobreakspace 7.1.5\null }).
Define the \emph{evaluation map}
\[
  \mu_Y\colon\Occ(Y)\longrightarrow\Map(c_n,Y),
  \qquad
  (\xi,\theta)\longmapsto\theta v_\xi(x).
\]
Write $\Occ^{\mathrm{triv}}(Y)\subseteq\Occ(Y)$ for the subspace of occurrences whose underlying span $\xi$ is trivial.
\end{definition}

\begin{proposition}[The evaluation of an occurrence is supported by its inserted molecule]
\label{prop:mocc-contraction}
Let $(Y,q)\in\Mol_n$.
\begin{enumerate}[label=\textup{(\roman*)}]
  \item\ilb{item:mocc-contraction-recovers-intrinsic-support} For every $(\xi,\theta)\in\Occ(Y)$, the triple $(\ins(\xi),x,\theta v_\xi)$ is an intrinsic support of $\mu_Y(\xi,\theta)\colon c_n\to Y$.
  \item\ilb{item:mocc-contraction-image-consists-factors} An $n$-cell $y\colon c_n\to Y$ lies in the image of $\pi_0\mu_Y$ if and only if $y$ is a \emph{factor} of $q$, that is, it lies in the smallest subset of $\pi_0\Map(c_n,Y)$ containing $q$ and containing $y_1$ and $y_2$ whenever it contains $y_2\circ_i y_1$ ($0\leq i<n$).
\end{enumerate}
\end{proposition}
\begin{proof}[prf:mocc-contraction]
\emph{Assertion~\lk{section*.657}{\textup{{\textup  {(i)}}\null }}.}
By \lk{proposition.7.1.8}{Proposition\nobreakspace 7.1.8\null }, $v_\xi\colon\ins(\xi)\inertto\subst(\xi)$ is inert, hence so is $\theta v_\xi\colon\ins(\xi)\inertto Y$; since $x\colon c_n\actto\ins(\xi)$ is active and $\theta v_\xi(x)=\mu_Y(\xi,\theta)$, this supports $\mu_Y(\xi,\theta)$.

\emph{Assertion~\lk{section*.658}{\textup{{\textup  {(ii)}}\null }}.}
If $(\xi,\theta)\in\Occ(Y)$ with $\xi=(S\xleftarrow{u}A\xrightarrow{t}X)$, then $e=u(a)\in\Gen_n(S)$ is a factor of the mark $s$ of $S$ by inductive generation (\lk{theorem.3.3.7}{Theorem\nobreakspace 3.3.7\null }), so $\mu_Y(\xi,\theta)=\theta v_\xi(x)\simeq\theta j_\xi(e)$ (\lk{section*.636}{Proposition\nobreakspace 7.1.10\null \nobreakspace\textup{{\textup  {(iii)}}\null }}) is a factor of $\theta j_\xi(s)\simeq q$.
Conversely, the pushout leg $v_{\eta(Y)}\colon Y\to\subst(\eta(Y))$ is an equivalence, and it preserves marks because the hole of $\eta(Y)$ is the mark of its host (\lk{section*.636}{Proposition\nobreakspace 7.1.10\null \nobreakspace\textup{{\textup  {(iii)}}\null }}).
Hence $q\simeq\mu_Y(\eta(Y),v_{\eta(Y)}^{-1})$ lies in the image of $\pi_0\mu_Y$.
If $y=\mu_Y(\xi,\theta)$ splits as $y=y_2\circ_i y_1$ in $Y$, then by~\lk{section*.657}{\textup{{\textup  {(i)}}\null }} and \lk{section*.262}{Lemma\nobreakspace 3.1.12\null \nobreakspace\textup{{\textup  {(ii)}}\null }} the support $X=\ins(\xi)$ splits as $X\simeq X_2\circ_i X_1$ along $R=\partial_i^+X_1\simeq\partial_i^-X_2$, with $X_1$ and $X_2$ supporting $y_1$ and $y_2$.
Replacing $X_1$ in $X$ by $\At(\partial X_1)$ yields $\xi_1=(X_2\circ_i\At(\partial X_1)\leftarrow\At(\partial X_1)\to X_1)$ with $\subst(\xi_1)\simeq X$ (\lk{proposition.7.1.8}{Proposition\nobreakspace 7.1.8\null }), and replacing $X_2$ by $\At(\partial X_2)$ yields $\xi_2=(\At(\partial X_2)\circ_i X_1\leftarrow\At(\partial X_2)\to X_2)$ with $\subst(\xi_2)\simeq X$.
Nested substitutions $m(\xi,\xi_1)$ and $m(\xi,\xi_2)$ (\lk{section*.639}{Proposition\nobreakspace 7.1.12\null \nobreakspace\textup{{\textup  {(i)}}\null }}) then exhibit $y_1$ and $y_2$ in the image of $\pi_0\mu_Y$.
\end{proof}

\begin{proposition}[Criteria for trivial substitution spans]
\label{prop:mocc-excess-free-trivial}
Let $\xi=(S\xleftarrow{u}A\xrightarrow{t}X)\in\SubSpan_n$ have hole $e=u(a)\in\Gen_n(S)$ and marks $s\colon c_n\actto S$ and $x\colon c_n\actto X$.
\begin{enumerate}[label=\textup{(\roman*)}]
  \item\ilb{item:mocc-excess-free-trivial-triviality-detected-distinguished-mark} The following are equivalent: $\xi$ is trivial; $u\colon A\to S$ is an equivalence; $s\simeq e$ in $\Map(c_n,S)$; $v_\xi\colon X\to\subst(\xi)$ is an equivalence.
  \item\ilb{item:mocc-excess-free-trivial-generator-surjectivity-forces-context} If $\Gen_n(S)=\{e\}$ and $\pi_0\Gen_m(v_\xi)\colon\pi_0\Gen_m(X)\to\pi_0\Gen_m(\subst(\xi))$ is surjective for every $0\leq m\leq n-1$, then $\xi$ is trivial.
  \item\ilb{item:mocc-excess-free-trivial-equality-marks-forces-substitution} If $v_\xi(x)\simeq j_\xi(s)$ in $\Map(c_n,\subst(\xi))$, then $\xi$ is trivial.
  \item\ilb{item:mocc-excess-free-trivial-atomic-substituted-result-forces-triviality} If $\subst(\xi)$ is an $n$-atom and $\Gen_n(X)\neq\varnothing$, then $\xi$ is trivial and $X$ is an $n$-atom.
\end{enumerate}
\end{proposition}
\begin{proof}[prf:mocc-excess-free-trivial]
We first show that $\xi$ is trivial if and only if $u$ is an equivalence.
If $\xi$ is trivial, then $u$ is an equivalence by \lk{definition.7.1.6}{Definition\nobreakspace 7.1.6\null }.
Conversely, suppose that $u$ is an equivalence.
Then $u^{-1}(s)$ is an active mark of the atom $A$, so $s\simeq u(a)=e$ (\lk{lemma.3.4.5}{Lemma\nobreakspace 3.4.5\null }), and the frame $t$ is equivalent to the counit $\varepsilon_X$ (\lk{section*.653}{Lemma\nobreakspace 7.1.19\null \nobreakspace\textup{{\textup  {(i)}}\null }}).
Hence $\xi\simeq\eta(X)$ is trivial.

\emph{Assertion~\lk{section*.661}{\textup{{\textup  {(ii)}}\null }}.}
Assume $\Gen_n(S)=\{e\}$ and $\pi_0\Gen_m(v_\xi)$ is surjective for every $0\leq m\leq n-1$.
If $u\colon A\to S$ were not an equivalence, \lk{lemma.3.4.4}{Lemma\nobreakspace 3.4.4\null } would give a degree $d$ and a nonempty summand $W\subseteq\Gen_d(S)$ disjoint from the image of $\Gen_d(u)$, with $\Gen_d(S)\simeq\Gen_d(A)\amalg W$.
Since $\Gen_n(u)$ identifies the two singleton top-generator spaces, $d<n$.
In degree $d$, the substitution pushout of \lk{proposition.7.1.8}{Proposition\nobreakspace 7.1.8\null } gives the equivalences
\[
  \Gen_d\bigl(\subst(\xi)\bigr)\;\simeq\;
  (\Gen_d(A)\amalg W)\mathop{\amalg}_{\Gen_d(A)}\Gen_d(X)
  \;\simeq\;\Gen_d(X)\amalg W.
\]
The image of $\pi_0\Gen_d(v_\xi)$ is disjoint from $\pi_0(W)$, contradicting surjectivity on components.
Thus $u$ is an equivalence, so $\xi$ is trivial.

\emph{Assertion~\lk{section*.660}{\textup{{\textup  {(i)}}\null }}.}
The first two conditions are equivalent, and they imply $s\simeq e$, as shown above.
If $u$ is an equivalence, then $r\colon A_{<n}\inertto S^-$ is an equivalence, so the pushout $\subst(\xi)\simeq S^-\amalg_{A_{<n}}X$ (\lk{proposition.7.1.8}{Proposition\nobreakspace 7.1.8\null }) makes $v_\xi$ an equivalence.
Conversely, if $s\simeq e$, then $(A,a,u)$ and $(S,s,\id_S)$ both support $s$, so $u$ is an equivalence by \lk{section*.88}{Proposition\nobreakspace 1.2.15\null \nobreakspace\textup{{\textup  {(vi)}}\null }}.
If $v_\xi$ is an equivalence, then $\Gen_n(v_\xi)$ is the inclusion of the $\Gen_n(X)$ summand with complement $\Gen_n(S)\setminus\{e\}$ (\lk{corollary.7.1.9}{Corollary\nobreakspace 7.1.9\null }), so $\Gen_n(S)=\{e\}$ and $\pi_0\Gen_m(v_\xi)$ is surjective for every $0\leq m\leq n-1$; hence $\xi$ is trivial by~\lk{section*.661}{\textup{{\textup  {(ii)}}\null }}.

\emph{Assertion~\lk{section*.662}{\textup{{\textup  {(iii)}}\null }}.}
If $v_\xi(x)\simeq j_\xi(s)$, then since $x$ and $j_\xi(s)$ are active (\lk{section*.634}{Proposition\nobreakspace 7.1.10\null \nobreakspace\textup{{\textup  {(i)}}\null }}) and $v_\xi$ is inert (\lk{proposition.7.1.8}{Proposition\nobreakspace 7.1.8\null }), \lk{section*.86}{Proposition\nobreakspace 1.2.15\null \nobreakspace\textup{{\textup  {(iv)}}\null }} and \lk{section*.87}{Proposition\nobreakspace 1.2.15\null \nobreakspace\textup{{\textup  {(v)}}\null }} force $v_\xi\colon X\xrightarrow{\simeq}\subst(\xi)$ to be an equivalence.
Now~\lk{section*.660}{\textup{{\textup  {(i)}}\null }} gives triviality.

\emph{Assertion~\lk{section*.663}{\textup{{\textup  {(iv)}}\null }}.}
If $\subst(\xi)$ is an $n$-atom and $\Gen_n(X)\neq\varnothing$, then $1=\#\Gen_n(\subst(\xi))=(\#\Gen_n(S)-1)+\#\Gen_n(X)$ (\lk{corollary.7.1.9}{Corollary\nobreakspace 7.1.9\null }, \lk{lemma.3.4.3}{Lemma\nobreakspace 3.4.3\null }) forces $\Gen_n(S)=\{e\}$ and $\Gen_n(X)=\{e_X\}$.
If $h\colon A_{e_X}\inertto X$ supports $e_X$, then $v_\xi h\colon A_{e_X}\inertto\subst(\xi)$ is inert and sends the mark of $A_{e_X}$ to the mark of $\subst(\xi)$, hence is an equivalence (\lk{section*.88}{Proposition\nobreakspace 1.2.15\null \nobreakspace\textup{{\textup  {(vi)}}\null }}).
Thus for every $m<n$, $\pi_0\Gen_m(v_\xi)$ is surjective.
By~\lk{section*.661}{\textup{{\textup  {(ii)}}\null }} and~\lk{section*.660}{\textup{{\textup  {(i)}}\null }}, $\xi$ is trivial and $v_\xi\colon X\xrightarrow{\simeq}\subst(\xi)$ is an equivalence, so $X$ is an $n$-atom.
\end{proof}

\begin{proposition}[Trivial occurrences form a contractible component]
\label{prop:mocc-trivial-occurrences}
For every $(Y,q)\in\Mol_n$, $\Occ^{\mathrm{triv}}(Y)\subseteq\Occ(Y)$ is a contractible union of path components, through which the projection $\fib_q(\mu_Y)\to\Occ(Y)$ factors, and $\fib_q(\mu_Y)\simeq\Omega_q\Map(c_n,Y)$.
\end{proposition}
\begin{proof}[prf:mocc-trivial-occurrences]
Let $(Y,q)\in\Mol_n$.
Since $\eta$ is fully faithful (\lk{theorem.7.1.20}{Theorem\nobreakspace 7.1.20\null }) and $\subst\circ\eta\simeq\id_{\Mol_n}$ (\lk{section*.637}{Proposition\nobreakspace 7.1.10\null \nobreakspace\textup{{\textup  {(iv)}}\null }}), $\Occ^{\mathrm{triv}}(Y)\simeq\fib_Y(\id_{\Mol_n^{\simeq}})\simeq\ast$ is a contractible union of path components of $\Occ(Y)$.
For every point of $\fib_q(\mu_Y)$ with underlying occurrence $(\xi',\theta)\in\Occ(Y)$, where $\xi'=(S'\xleftarrow{u'}A'\xrightarrow{t'}X')$ has marks $s'$ and $x'$, we have $\theta v_{\xi'}(x')\simeq q\simeq\theta j_{\xi'}(s')$, so $v_{\xi'}(x')\simeq j_{\xi'}(s')$ and $\xi'$ is trivial by \lk{section*.662}{Proposition\nobreakspace 7.1.23\null \nobreakspace\textup{{\textup  {(iii)}}\null }}.
Thus the projection $\fib_q(\mu_Y)\to\Occ(Y)$ factors through the union of path components $\Occ^{\mathrm{triv}}(Y)\subseteq\Occ(Y)$.
On $\Occ^{\mathrm{triv}}(Y)\simeq\ast$, $\mu_Y$ is constant at $q$, so $\fib_q(\mu_Y)\simeq\fib_q(\ast\xrightarrow{q}\Map(c_n,Y))\simeq\Omega_q\Map(c_n,Y)$.
\end{proof}

Substitution diagrams form a double Segal space $\Nest_n$ (\lk{definition.7.1.27}{Definition\nobreakspace 7.1.27\null }) that is bilaterally complete (\lk{proposition.7.1.32}{Proposition\nobreakspace 7.1.32\null }); staircase recognition (\lk{proposition.A.2.3}{Proposition\nobreakspace A.2.3\null }) then produces $\Mol_n^+$ (\lk{theorem.7.1.41}{Theorem\nobreakspace 7.1.41\null }).

\begin{definition}[Triangle posets]
\label{def:mocc-triangle-posets}
For $b\geq0$, let $T_b$ be the poset of pairs $(i,j)$ with $-1\leq i\leq j\leq b$ and $j\geq0$, ordered by
\[
  (i,j)\leq(i',j')\quad\Longleftrightarrow\quad i'\leq i\text{ and }j\leq j',
\]
and let $Z_b\hookrightarrow T_b$ be the full subposet of pairs with $j-i\leq1$ (the bottom two rows in $T_2$ below):
\[
  \dg{82}{306.96506pt}{52.71176pt}{52.71176pt}
\]
A monotone map $\phi\colon[b]\to[b']$ induces a poset map $T_\phi\colon T_b\to T_{b'}$, $(i,j)\mapsto(\phi(i),\phi(j))$, where $\phi(-1):=-1$.
\end{definition}

\begin{definition}[Substitution diagrams]
\label{def:mocc-substitution-diagrams}
A \emph{substitution diagram} of length $b\geq0$ is a functor $F\colon T_b\to\Catn{n}$ (\lk{definition.7.1.25}{Definition\nobreakspace 7.1.25\null }) such that:
\begin{enumerate}[label=\textup{(\arabic*)}]
  \item\ilb{item:mocc-nested-occurrences-pushout-condition} for all $-1\leq i\leq l\leq j\leq b$ with $l\geq0$, the square with vertices $F(l,l)$, $F(i,l)$, $F(l,j)$, $F(i,j)$ is a pushout in $\Catn{n}$;
  \item\ilb{item:mocc-nested-occurrences-frame-condition} for all $-1\leq i\leq l\leq b$ with $l\geq0$, $F(l,l)\to F(i,l)$ is a frame (\lk{definition.7.1.2}{Definition\nobreakspace 7.1.2\null });
  \item\ilb{item:mocc-nested-occurrences-inert-condition} for all $0\leq i\leq j\leq b$, $F(i,i)\to F(i,j)$ is inert.
\end{enumerate}
Let $\Nest_{n,b}$ be the subcategory of $\Fun(T_b,\Catn{n})$ spanned by the substitution diagrams and those natural transformations whose components at each $n$-atom $F(l,l)$ ($0\leq l\leq b$) preserve its unique top generating cell (\lk{definition.3.3.1}{Definition\nobreakspace 3.3.1\null }, \lk{lemma.3.4.5}{Lemma\nobreakspace 3.4.5\null }).
\end{definition}

\begin{definition}[The simplicial $\infty$-category $\Nest_n$]
\label{def:mocc-nested-occurrences}
Let $\phi\colon[b]\to[b']$ be monotone.
Since $\phi(-1)=-1$, every triple $-1\leq i\leq l\leq j\leq b$ with $l\geq0$ goes to a triple $-1\leq\phi(i)\leq\phi(l)\leq\phi(j)\leq b'$ with $\phi(l)\geq0$.
Hence precomposition along $T_\phi\colon T_b\to T_{b'}$ (\lk{definition.7.1.25}{Definition\nobreakspace 7.1.25\null }) preserves the conditions \lk{section*.666}{\textup{{\textup  {(1)}}\null }}--\lk{section*.668}{\textup{{\textup  {(3)}}\null }} and the top-generator condition on morphisms, and carries $\Nest_{n,b'}$ into $\Nest_{n,b}$ (\lk{definition.7.1.26}{Definition\nobreakspace 7.1.26\null }).
These functors assemble the $\infty$-categories $\Nest_{n,b}$ into a simplicial $\infty$-category
\[
  \Nest_n\colon\Delta^{\op}\longrightarrow\CatInf,
\]
with associated bisimplicial space $\Nest_n[a,b]:=\Map([a],\Nest_{n,b})$.
\end{definition}

\begin{notation}[Restriction maps on $\Nest_n$]
\label{not:mocc-nest-restrictions}
For $\Nest_n$ (\lk{definition.7.1.27}{Definition\nobreakspace 7.1.27\null }) and $b\geq0$, write $\operatorname{res}_{\{b\}}\colon\Nest_{n,b}\to\Nest_{n,0}$ for restriction to $\{b\}\hookrightarrow[b]$; for $b\geq1$, write $\operatorname{res}_{[b-1]}\colon\Nest_{n,b}\to\Nest_{n,b-1}$ for restriction along $[b-1]\hookrightarrow[b]$ and $\operatorname{res}_{\{b-1,b\}}\colon\Nest_{n,b}\to\Nest_{n,1}$ for restriction along $\{b-1,b\}\hookrightarrow[b]$.
\end{notation}

\begin{lemma}[Substitution diagrams are left Kan extended from zigzags]
\label{lem:mocc-double-category}
For every $b\geq0$:
\begin{enumerate}[label=\textup{(\roman*)}]
  \item\ilb{item:mocc-double-category-pushout-diagrams-left-kan-extensions} A functor $F\colon T_b\to\Catn{n}$ satisfies~\lk{section*.666}{\textup{{\textup  {(1)}}\null }} (\lk{definition.7.1.26}{Definition\nobreakspace 7.1.26\null }) if and only if it is a left Kan extension of $F|_{Z_b}$.
  \item\ilb{item:mocc-double-category-zigzag-presentation-nested-occurrences} Restriction to $Z_b$ identifies $\Nest_{n,b}$ with the subcategory of $\Fun(Z_b,\Catn{n})$ spanned by zigzags
  \[
    Y_0\xleftarrow{\ t_0\ }A_0\xrightarrow{\ u_1\ }S_1\xleftarrow{\ t_1\ }A_1\xrightarrow{\ u_2\ }\cdots\xrightarrow{\ u_b\ }S_b\xleftarrow{\ t_b\ }A_b
  \]
  with frames $t_l$ and inert maps $u_l$, and natural transformations preserving the unique top generating cell of each $A_l$.
\end{enumerate}
\end{lemma}
\begin{proof}[prf:mocc-double-category]
\emph{Assertion~\lk{section*.669}{\textup{{\textup  {(i)}}\null }}.}
For $(i,j)\in T_b$, the subposet $Z(i,j)=(Z_b)_{/(i,j)}$ has a greatest element when $j-i\leq1$, and for $j-i\geq2$ is the pushout of $Z(i,j-1)$ and $Z(j-1,j)$ over $(j-1,j-1)$.
By \lk{proposition.A.1.7}{Proposition\nobreakspace A.1.7\null } and induction on $j-i$, $F$ is a left Kan extension of $F|_{Z_b}$ if and only if the squares of~\lk{section*.666}{\textup{{\textup  {(1)}}\null }} with $l=j-1$ are pushouts, which by pushout pasting (\cite[{Proposition~7.6.2.40, \href{https://kerodon.net/tag/03FZ}{Tag\nobreakspace 03FZ}}]{Lur18}) is equivalent to~\lk{section*.666}{\textup{{\textup  {(1)}}\null }}.

\emph{Assertion~\lk{section*.670}{\textup{{\textup  {(ii)}}\null }}.}
By~\lk{section*.669}{\textup{{\textup  {(i)}}\null }} and \lk{proposition.A.1.8}{Proposition\nobreakspace A.1.8\null }, restricting to $Z_b$ identifies the diagrams satisfying~\lk{section*.666}{\textup{{\textup  {(1)}}\null }} with $\Fun(Z_b,\Catn{n})$.
Conditions~\lk{section*.667}{\textup{{\textup  {(2)}}\null }} and~\lk{section*.668}{\textup{{\textup  {(3)}}\null }} on $Z_b$ are the stated conditions on $t_l$ and $u_l$; conversely, induction on $j-i$ together with \lk{proposition.7.1.8}{Proposition\nobreakspace 7.1.8\null } and \lk{proposition.7.1.10}{Proposition\nobreakspace 7.1.10\null }\lk{section*.634}{\textup{{\textup  {(i)}}\null }}--\lk{section*.635}{\textup{{\textup  {(ii)}}\null }} shows that every left Kan extension pushout $F(i,j)=F(i,j-1)\amalg_{A_{j-1}}S_j$ satisfies~\lk{section*.667}{\textup{{\textup  {(2)}}\null }} and~\lk{section*.668}{\textup{{\textup  {(3)}}\null }}.
\end{proof}

\begin{lemma}[$\Nest_{n,0}\simeq\Mol_n$ and $\Nest_{n,1}\simeq\SubSpan_n$]
\label{lem:mocc-nest-low-degrees}
Under \lk{section*.670}{Lemma\nobreakspace 7.1.29\null \nobreakspace\textup{{\textup  {(ii)}}\null }} and \lk{notation.7.1.28}{Notation\nobreakspace 7.1.28\null }, there are equivalences
\[
  \Nest_{n,0}\xrightarrow{\ \simeq\ }\Mol_n,
  \qquad
  \Nest_{n,1}\xrightarrow{\ \simeq\ }\SubSpan_n,
\]
sending $(t\colon A\to Y)\mapsto(Y,t(a))$ in degree~$0$, and identifying $\operatorname{res}_{[0]}$ with $\ins$, $\operatorname{res}_{\{1\}}$ with $\subst$, and $s_0$ with $\eta$.
Moreover, on $\Nest_{n,2}$, the face map $d_1\colon\Nest_{n,2}\to\Nest_{n,1}$ restricts to $\{0,2\}$ and identifies with the nested-substitution functor $m$ of \lk{construction.7.1.11}{Construction\nobreakspace 7.1.11\null }.
\end{lemma}
\begin{proof}[prf:mocc-nest-low-degrees]
At $b=0$, the zigzag of \lk{section*.670}{Lemma\nobreakspace 7.1.29\null \nobreakspace\textup{{\textup  {(ii)}}\null }} is the subcategory $\operatorname{Fr}_n^{\mathrm{unm}}$ of \lk{definition.7.1.18}{Definition\nobreakspace 7.1.18\null }, so \lk{lemma.7.1.19}{Lemma\nobreakspace 7.1.19\null }\lk{section*.653}{\textup{{\textup  {(i)}}\null }}--\lk{section*.654}{\textup{{\textup  {(ii)}}\null }} yield the equivalences $\Nest_{n,0}=\operatorname{Fr}_n^{\mathrm{unm}}\xleftarrow{\simeq}\operatorname{Fr}_n\xrightarrow{\simeq}\Mol_n$ sending $(t\colon A\to Y)\mapsto(Y,t(a))$ with inverse $Y\mapsto\varepsilon_Y$.

At $b=1$, a zigzag $Y_0\xleftarrow{t_0}A_0\xrightarrow{u_1}S_1\xleftarrow{t_1}A_1$ in $\Nest_{n,1}$ belongs to the full subcategory of
\[
  \operatorname{Fr}_n^{\mathrm{unm}}\mathop{\times}_{\Catn{n}}\Fun([1],\Catn{n})\mathop{\times}_{\Catn{n}}\operatorname{Fr}_n^{\mathrm{unm}}
\]
where $u_1$ is inert.
By \lk{lemma.7.1.19}{Lemma\nobreakspace 7.1.19\null }\lk{section*.653}{\textup{{\textup  {(i)}}\null }}--\lk{section*.654}{\textup{{\textup  {(ii)}}\null }}, replacing the right factor $\operatorname{Fr}_n^{\mathrm{unm}}$ by $\Mol_n$ and factoring $\ev_0\colon\operatorname{Fr}_n\to\Catn{n}$ through $\Mol_n^{\mathrm{at}}\hookrightarrow\Mol_n$ identifies $\Nest_{n,1}$ with $\SubSpan_n$ (\lk{definition.7.1.4}{Definition\nobreakspace 7.1.4\null }).
Under this identification, $\operatorname{res}_{[0]}$ corresponds to $\ins$ and $s_0$ to $\eta$.
Since $F(-1,1)=Y_0\amalg_{A_0}S_1=\subst(\xi)$ (\lk{construction.7.1.5}{Construction\nobreakspace 7.1.5\null }), $\operatorname{res}_{\{1\}}$ corresponds to $\subst$.

For $F\in\Nest_{n,2}$, write $(\xi_2,\xi_1)$ for its successive spans as in \lk{construction.7.1.11}{Construction\nobreakspace 7.1.11\null }, so that $S_1=F(0,1)$ and $A_2=F(1,1)$.
The frame $t_2\colon A_2\to F(-1,1)\simeq\subst(\xi_1)$ is the composite of $F(1,1)\to F(0,1)$ with $j_{\xi_1}$, so $\At\dashv\partial$ identifies $F(1,1)\to F(0,1)$ with the frame $t_2'$ (\lk{section*.635}{Proposition\nobreakspace 7.1.10\null \nobreakspace\textup{{\textup  {(ii)}}\null }}, \lk{theorem.3.3.3}{Theorem\nobreakspace 3.3.3\null }).
The host of its restriction to $\{0,2\}$ is
\[
  F(0,2)\simeq S_2\amalg_{A_2}S_1
\]
by the pushout condition at $(i,l,j)=(0,1,2)$ (\lk{section*.666}{Definition\nobreakspace 7.1.26\null \nobreakspace\textup{{\textup  {(1)}}\null }}).
Functoriality of $F$ identifies the inert leg of the restricted zigzag with $A_1\xrightarrow{u_1}S_1\xrightarrow{v}F(0,2)$.
The active leg is $t_1\colon A_1\to X$ from the original zigzag.
These identifications are natural in $F$ by restriction and the universal property of the pushout.
Thus $d_1$ corresponds to $m$ under the degree-$1$ equivalence.
\end{proof}

\begin{proposition}[$\Nest_n$ is a Segal object whose last vertex is a left fibration]
\label{prop:mocc-nest-segal}
For $\Nest_n$ (\lk{definition.7.1.27}{Definition\nobreakspace 7.1.27\null }) and its restrictions (\lk{notation.7.1.28}{Notation\nobreakspace 7.1.28\null }):
\begin{enumerate}[label=\textup{(\roman*)}]
  \item\ilb{item:mocc-nest-segal-condition} For every $b\geq2$, the restriction functor
  \[
    \bigl(\operatorname{res}_{[b-1]},\operatorname{res}_{\{b-1,b\}}\bigr)\colon\Nest_{n,b}\xrightarrow{\ \simeq\ }\Nest_{n,b-1}\mathop{\times}_{\operatorname{res}_{\{b-1\}},\Nest_{n,0},\operatorname{res}_{[0]}}\Nest_{n,1}
  \]
  is an equivalence of $\infty$-categories.
  \item\ilb{item:mocc-nest-segal-left-fibration} For every $b\geq0$, restriction to the last vertex $\operatorname{res}_{\{b\}}\colon\Nest_{n,b}\to\Nest_{n,0}$ is a left fibration of $\infty$-categories.
\end{enumerate}
\end{proposition}
\begin{proof}[prf:mocc-nest-segal]
\emph{Assertion~\lk{section*.673}{\textup{{\textup  {(i)}}\null }}.}
Let $\cZ$ be the $\infty$-category of cospans $B\xrightarrow{u}S\xleftarrow{t}A$ in $\Catn{n}$ with $u$ inert and $t$ a frame, and of natural transformations preserving the unique top generating cell of $A$.
We first show that for every $k\geq1$, restriction to $Z_{k-1}$ and to the last cospan $(k-1,k-1)\to(k-1,k)\leftarrow(k,k)$ gives an equivalence
\[
  \Nest_{n,k}\xrightarrow{\ \simeq\ }\Nest_{n,k-1}\mathop{\times}_{\Catn{n}}\cZ,
\]
formed along evaluation at $(k-1,k-1)$ and at $B$.
Every chain of $Z_k$ lies in $Z_{k-1}$ or in the last cospan, and the two meet in $(k-1,k-1)$.
Thus the nerve of $Z_k$ is the pushout of their nerves over a point, and $\Fun(Z_k,\Catn{n})$ is the corresponding pullback over $\Catn{n}$.
In the zigzag presentation of $\Nest_{n,k}$ (\lk{section*.670}{Lemma\nobreakspace 7.1.29\null \nobreakspace\textup{{\textup  {(ii)}}\null }}), the conditions on $u_k$, on $t_k$ and at $A_k$ are those of $\cZ$.
All other conditions are those of $\Nest_{n,k-1}$, including the condition at the atom $A_{k-1}$, which is the source of the frame $t_{k-1}$.
Hence the pullback restricts to the displayed equivalence.

For $k=1$, it identifies $\operatorname{res}_{[0]}\colon\Nest_{n,1}\to\Nest_{n,0}$ with the projection of $\Nest_{n,0}\times_{\Catn{n}}\cZ$ to its first factor.
Evaluation of $\Nest_{n,b-1}$ at $(b-1,b-1)$ is the composite of $\operatorname{res}_{\{b-1\}}$ with evaluation of $\Nest_{n,0}$ at the source of the frame.
Hence for $b\geq2$, the restriction functor in~\lk{section*.673}{\textup{{\textup  {(i)}}\null }} is the equivalence
\[
  \Nest_{n,b}\;\simeq\;\Nest_{n,b-1}\mathop{\times}_{\Catn{n}}\cZ\;\simeq\;\Nest_{n,b-1}\mathop{\times}_{\Nest_{n,0}}\Nest_{n,1}.
\]

\emph{Assertion~\lk{section*.674}{\textup{{\textup  {(ii)}}\null }}.}
We induct on $b\geq0$.
For $b=0$, $\operatorname{res}_{\{0\}}=\id_{\Nest_{n,0}}$ is a left fibration.
For $b=1$, $\operatorname{res}_{\{1\}}$ identifies with $\subst\colon\SubSpan_n\to\Mol_n$ (\lk{lemma.7.1.30}{Lemma\nobreakspace 7.1.30\null }), which is a left fibration by \lk{theorem.7.1.20}{Theorem\nobreakspace 7.1.20\null }.
For $b\geq2$, fix $F\in\Nest_{n,b}$ and write $F':=\operatorname{res}_{[b-1]}(F)$, $y:=\operatorname{res}_{\{b-1\}}(F)$, and $\xi:=\operatorname{res}_{\{b-1,b\}}(F)$.
Applying fixed-source arrow spaces $\operatorname{Ar}^{\simeq}(-)_F$ to~\lk{section*.673}{\textup{{\textup  {(i)}}\null }} yields
\[
  \operatorname{Ar}^{\simeq}(\Nest_{n,b})_F
  \;\simeq\;
  \operatorname{Ar}^{\simeq}(\Nest_{n,b-1})_{F'}\mathop{\times}_{\operatorname{Ar}^{\simeq}(\Nest_{n,0})_y}\operatorname{Ar}^{\simeq}(\Nest_{n,1})_\xi.
\]
By the induction hypothesis and \lk{lemma.7.1.17}{Lemma\nobreakspace 7.1.17\null }, the left factor projects by an equivalence to $\operatorname{Ar}^{\simeq}(\Nest_{n,0})_y$, so $\operatorname{Ar}^{\simeq}(\Nest_{n,b})_F\xrightarrow{\simeq}\operatorname{Ar}^{\simeq}(\Nest_{n,1})_\xi$.
Composing with $\operatorname{Ar}^{\simeq}(\Nest_{n,1})_\xi\xrightarrow{\simeq}\operatorname{Ar}^{\simeq}(\Nest_{n,0})_{\operatorname{res}_{\{b\}}(F)}$ (from the case $b=1$) and invoking \lk{lemma.7.1.17}{Lemma\nobreakspace 7.1.17\null } shows that $\operatorname{res}_{\{b\}}$ is a left fibration.
\end{proof}

\begin{proposition}[Completeness of $\Nest_n$]
\label{prop:mocc-nest-complete}
For every $n\geq1$ and every $a\geq0$, the simplicial space $\Nest_n[a,\bullet]\colon\Delta^{\op}\to\Spa$ is a complete Segal space.
Moreover, the square-determining map $(d_1^{\mathrm{h}},d_0^{\mathrm{v}})\colon\Nest_n[1,1]\to\Nest_n[0,1]\times_{\Nest_n[0,0]}\Nest_n[1,0]$ is an equivalence.
\end{proposition}
\begin{proof}[prf:mocc-nest-complete]
\emph{Case~$a=0$.}
The simplicial space $\Nest_n[0,\bullet]=\Nest_{n,\bullet}^{\simeq}$ is a Segal space by \lk{section*.673}{Proposition\nobreakspace 7.1.31\null \nobreakspace\textup{{\textup  {(i)}}\null }}.
Working in the shifted universe pair $(\mathcal U_1,\mathcal U_2)$ (\lk{convention.1.1.1}{Convention\nobreakspace 1.1.1\null }), let $N(\Catn{n})_b:=\Fun([b],\Catn{n})^{\simeq}$ be the complete Segal space of $\Catn{n}$.
Restricting $F\colon T_b\to\Catn{n}$ along the cosimplicial map $[b]\to T_b$, $i\mapsto(-1,i)$, defines a map of Segal spaces $\Nest_n[0,\bullet]\to N(\Catn{n})$ sending $\xi=(S\xleftarrow{u}A\xrightarrow{t}X)\in\Nest_n[0,1]\simeq\SubSpan_n^{\simeq}$ to $v_\xi\colon X\inertto\subst(\xi)$.
If $\xi$ is an equivalence in $\Nest_n[0,\bullet]$, its image $v_\xi$ is an equivalence in $\Catn{n}$, so $\xi$ is trivial by \lk{section*.660}{Proposition\nobreakspace 7.1.23\null \nobreakspace\textup{{\textup  {(i)}}\null }}.
It therefore lies in the essential image of $s_0=\eta^{\simeq}\colon\Mol_n^{\simeq}\to\SubSpan_n^{\simeq}$ (\lk{lemma.7.1.30}{Lemma\nobreakspace 7.1.30\null }).
Because $\eta$ is fully faithful (\lk{theorem.7.1.20}{Theorem\nobreakspace 7.1.20\null }), $s_0\colon\Nest_n[0,0]\to\Nest_n[0,1]$ is a monomorphism onto the equivalences of $\Nest_n[0,\bullet]$, so $\Nest_n[0,\bullet]$ is complete.

\emph{Case~$a=1$.}
Applying $\Map([1],-)$ to \lk{section*.673}{Proposition\nobreakspace 7.1.31\null \nobreakspace\textup{{\textup  {(i)}}\null }} makes $\Nest_n[1,\bullet]$ a Segal space.
By \lk{theorem.7.1.20}{Theorem\nobreakspace 7.1.20\null }, \lk{lemma.7.1.17}{Lemma\nobreakspace 7.1.17\null }, and \lk{lemma.7.1.30}{Lemma\nobreakspace 7.1.30\null }, the square-determining map $(d_1^{\mathrm{h}},d_0^{\mathrm{v}})\colon\Nest_n[1,1]\xrightarrow{\simeq}\Nest_n[0,1]\times_{\Nest_n[0,0]}\Nest_n[1,0]$ is an equivalence, proving the last assertion.
Since $d_0^{\mathrm{v}}\circ s_0^{\mathrm{v}}\simeq\id_{\Nest_n[0,0]}$ (as $\subst\circ\eta\simeq\id_{\Mol_n}$), pulling back along $s_0^{\mathrm{v}}\colon\Nest_n[0,0]\to\Nest_n[0,1]$ yields the cartesian diagram
\[
  \dg{83}{132.92981pt}{29.3357pt}{29.3357pt}
\]
By the case $a=0$, the bottom map is a monomorphism onto the equivalences of $\Nest_n[0,\bullet]$, so its pullback $s_0^{\mathrm{v}}\colon\Nest_n[1,0]\to\Nest_n[1,1]$ is a monomorphism containing every arrow sent by $d_1^{\mathrm{h}}$ to an equivalence in $\Nest_n[0,\bullet]$.
In particular, it contains every equivalence of $\Nest_n[1,\bullet]$, so $\Nest_n[1,\bullet]$ is complete.

\emph{Case~$a\geq2$.}
The Segal decomposition $\Nest_n[a,\bullet]\simeq\Nest_n[1,\bullet]\times_{\Nest_n[0,\bullet]}\cdots\times_{\Nest_n[0,\bullet]}\Nest_n[1,\bullet]$ exhibits $\Nest_n[a,\bullet]$ as a limit of complete Segal spaces, which is therefore complete.
\end{proof}

\begin{construction}[The staircase simplicial space]
\label{con:mocc-staircase}
For $k\geq0$, let $\mathrm{St}_k:=\operatorname{Ar}^{\mathrm{DC}}([k])\in\PSh(\Delta\times\Delta)$ (\cite[{Construction~3.8 and Remark~3.9}]{Jur26}) be the discrete bisimplicial set with
\[
  (\mathrm{St}_k)_{a,b}\;=\;\Map\bigl([b]\star[a],[k]\bigr)\;\cong\;\bigl\{(\alpha,\beta):\ \alpha\colon[a]\to[k],\ \beta\colon[b]\to[k]\text{ monotone},\ \beta(b)\leq\alpha(0)\bigr\},
\]
cosimplicial in $[k]\in\Delta$ by postcomposition.
For a bisimplicial space $\mathbb D[\bullet,\bullet]\in\PSh(\Delta\times\Delta)$, define its \emph{staircase simplicial space} $\Stair(\mathbb D)\in\PSh(\Delta)$ (\cite[{Construction~3.10}]{Jur26}) by
\[
  \Stair(\mathbb D)_k:=\Map_{\PSh(\Delta\times\Delta)}\bigl(\mathrm{St}_k,\mathbb D[\bullet,\bullet]\bigr).
\]
For a simplicial $\infty$-category $\mathbb D_\bullet\colon\Delta^{\op}\to\CatInf$, we apply this to $\mathbb D[a,b]=\Map([a],\mathbb D_b)$.
\end{construction}

\begin{construction}[Semi-simplicial staircases]
\label{con:emod-staircases-semi}
Let $j_1\colon\Delta\times\Delta_{\inj}\to\Delta\times\Delta$ be the wide inclusion.
For each $k\geq0$, define $\mathrm{St}_k^{\mathrm{semi}}\in\PSh(\Delta\times\Delta_{\inj})$, cosimplicially in $[k]\in\Delta_{\inj}$, by
\[
  (\mathrm{St}_k^{\mathrm{semi}})_{a,b}
  =\bigl\{(\alpha,\beta):\alpha\colon[a]\to[k]\text{ in }\Delta,\ \beta\colon[b]\hookrightarrow[k]\text{ injective},\ \beta(b)\leq\alpha(0)\bigr\}.
\]
Writing $A\boxtimes B$ for the external product $(A\boxtimes B)_{a,b}=A_a\times B_b$, for $0\leq m\leq k$ let $\Delta^{[m,k]}\boxtimes\Delta_{\inj}^{[0,m]}\subseteq\mathrm{St}_k^{\mathrm{semi}}$ be the representable subpresheaf spanned by pairs $(\alpha,\beta)$ with $\im(\alpha)\subseteq[m,k]$ and $\im(\beta)\subseteq[0,m]$.
\end{construction}

\begin{lemma}[Semi-simplicial presentation of staircases]
\label{lem:emod-staircase-semi}
Let $k\geq0$; we use \lk{construction.7.1.34}{Construction\nobreakspace 7.1.34\null }.
Then $\mathrm{St}_k^{\mathrm{semi}}$ is the finite zigzag colimit of the representables $\Delta^{[m,k]}\boxtimes\Delta_{\inj}^{[0,m]}$ for $0\leq m\leq k$, glued along $\Delta^{[m+1,k]}\boxtimes\Delta_{\inj}^{[0,m]}$.
Left Kan extension along $j_1$ yields a natural equivalence in $\PSh(\Delta\times\Delta)$, cosimplicial in $[k]\in\Delta_{\inj}$,
\[
  (j_1)_!\mathrm{St}_k^{\mathrm{semi}}\xrightarrow{\;\simeq\;}\mathrm{St}_k.
\]
\end{lemma}
\begin{proof}[prf:emod-staircase-semi]
Every pair $(\alpha,\beta)\in(\mathrm{St}_k^{\mathrm{semi}})_{a,b}$ satisfies $\beta(b)\leq\alpha(0)$.
Set $m_-=\beta(b)$ and $m_+=\alpha(0)$.
Then $(\alpha,\beta)$ lies in $\Delta^{[m,k]}\boxtimes\Delta_{\inj}^{[0,m]}$ if and only if $m_-\leq m\leq m_+$, and lies in the overlap $\Delta^{[m+1,k]}\boxtimes\Delta_{\inj}^{[0,m]}$ if and only if $m_-\leq m<m_+$.
The full subdiagram of the zigzag containing $(\alpha,\beta)$ is therefore the subdivided interval on vertices $m_-,\ldots,m_+$ and edges $(m,m+1)$ ($m_-\leq m<m_+$), whose colimit of points in $\Spa$ is contractible.
Since colimits in $\PSh(\Delta\times\Delta_{\inj})$ are computed pointwise, the inclusions exhibit $\mathrm{St}_k^{\mathrm{semi}}$ as the stated zigzag colimit of representables.
The same interval argument gives the corresponding zigzag colimit presentation of $\mathrm{St}_k$ in $\PSh(\Delta\times\Delta)$ (\lk{construction.7.1.33}{Construction\nobreakspace 7.1.33\null }) using $\Delta^{[m,k]}\boxtimes\Delta^{[0,m]}$ glued along $\Delta^{[m+1,k]}\boxtimes\Delta^{[0,m]}$.
As a left adjoint, $(j_1)_!$ preserves colimits, and by the Yoneda lemma (\cite[{Proposition~8.3.1.3, \href{https://kerodon.net/tag/03M5}{Tag\nobreakspace 03M5}}]{Lur18}, \cite[{Proposition~8.4.2.5, \href{https://kerodon.net/tag/03W6}{Tag\nobreakspace 03W6}}]{Lur18}) it sends each representable $\Delta^p\boxtimes\Delta_{\inj}^q$ to $\Delta^p\boxtimes\Delta^q$.
Applying $(j_1)_!$ to the presentation of $\mathrm{St}_k^{\mathrm{semi}}$ therefore yields the equivalence $(j_1)_!\mathrm{St}_k^{\mathrm{semi}}\xrightarrow{\simeq}\mathrm{St}_k$.
\end{proof}

\begin{notation}[$\infty$-Categories with an orthogonal factorization system]
\label{not:mocc-ofs-categories}
Write $\CatInf^{\mathrm{OFS}}$ for the $\infty$-category of $\infty$-categories equipped with an orthogonal factorization system $(L,R)$ and functors preserving $L$ and $R$.
\end{notation}

\begin{definition}[{Factorization double $\infty$-categories (\cite[{Definitions~2.5 and~3.2}]{Jur26})}]
\label{def:mocc-factorization-double-categories}
Write $\mathsf{DblCat}^{\mathrm{OF}}_\infty$ for the full subcategory of $\PSh(\Delta\times\Delta)$ spanned by bisimplicial spaces $D$ such that:
\begin{enumerate}[label=\textup{(\arabic*)}]
  \item\ilb{item:mocc-factorization-double-categories-complete-segal} every row $D[\bullet,b]$ and every column $D[a,\bullet]$ is a complete Segal space;
  \item\ilb{item:mocc-factorization-double-categories-square-determining} the square-determining map $(d_1^{\mathrm{h}},d_0^{\mathrm{v}})\colon D[1,1]\to D[0,1]\times_{D[0,0]}D[1,0]$ is an equivalence.
\end{enumerate}
\end{definition}

\begin{definition}[{The double $\infty$-category of squares (\cite[{Lemma~3.4}]{Jur26})}]
\label{def:mocc-squares}
For $(\cC,L,R)\in\CatInf^{\mathrm{OFS}}$ (\lk{notation.7.1.36}{Notation\nobreakspace 7.1.36\null }), by \cite[{Lemma~3.4}]{Jur26}, the unions of path components of $\Map([a]\times[b],\cC)$ sending horizontal edges to $L$ and vertical edges to $R$ form a bisimplicial space $\operatorname{Sq}(\cC,L,R)\in\PSh(\Delta\times\Delta)$, called the double $\infty$-category of \emph{squares} of $(\cC,L,R)$.
\end{definition}

\begin{notation}[The staircase of nested occurrences]
\label{not:mocc-plus-category}
For $n\geq1$, write $\Mol_n^+:=\Stair(\Nest_n)\in\PSh(\Delta)$ for the staircase simplicial space (\lk{construction.7.1.33}{Construction\nobreakspace 7.1.33\null }) of $\Nest_n$ (\lk{definition.7.1.27}{Definition\nobreakspace 7.1.27\null }).
\end{notation}

\begin{notation}[Globular molecules in $\Mol_n^+$]
\label{not:mocc-globular-plus-subcategory}
Write $\cG_n^+\hookrightarrow\Mol_n^+$ for the full subcategory spanned by globular $n$-molecules (\lk{definition.5.3.10}{Definition\nobreakspace 5.3.10\null }).
\end{notation}

\begin{theorem}[$\Mol_n^+$ is an $\infty$-category with an active--inert factorization system]
\label{thm:mocc-plus-category}
For every $n\geq1$, $\Nest_n\in\mathsf{DblCat}^{\mathrm{OF}}_\infty$ (\lk{definition.7.1.37}{Definition\nobreakspace 7.1.37\null }), and its staircase $\Mol_n^+$ (\lk{notation.7.1.39}{Notation\nobreakspace 7.1.39\null }) is a complete Segal space presenting an $\infty$-category with object space $\Mol_n^{\simeq}$.
The wide monomorphisms $\Mol_n\to\Mol_n^+$ and $\Nest_n[0,\bullet]\to\Mol_n^+$ of \lk{proposition.A.2.2}{Proposition\nobreakspace A.2.2\null } define subcategories $\Act$ (\emph{active}) and $\Inert$ (\emph{inert}) forming an orthogonal factorization system $(\Act,\Inert)$ on $\Mol_n^+$, with $(\Mol_n^+)^{\Act}\simeq\Mol_n$, $(\Mol_n^+)^{\Inert}\simeq\Nest_n[0,\bullet]$, and the space of inert arrows with target $Q\in\Mol_n^+$ equal to $\Occ(Q)$.
\end{theorem}
\begin{proof}[prf:mocc-plus-category]
Every row $\Nest_n[\bullet,b]=\Map([\bullet],\Nest_{n,b})$ is a complete Segal space, and every column $\Nest_n[a,\bullet]$ is complete by \lk{proposition.7.1.32}{Proposition\nobreakspace 7.1.32\null }.
The square-determining map is an equivalence by the same proposition.
Thus $\Nest_n\in\mathsf{DblCat}^{\mathrm{OF}}_\infty$ (\lk{definition.7.1.37}{Definition\nobreakspace 7.1.37\null }).
Applying \lk{proposition.A.2.2}{Proposition\nobreakspace A.2.2\null } yields the complete Segal space $\Mol_n^+=\Stair(\Nest_n)\in\CatInf^{\mathrm{OFS}}$ with object space $\Nest_n[0,0]\simeq\Mol_n^{\simeq}$, arrow space $\operatorname{Ar}^{\simeq}(\Mol_n)\times_{\Mol_n^{\simeq}}\SubSpan_n^{\simeq}$, and orthogonal factorization system $(\Act,\Inert)$ satisfying $(\Mol_n^+)^{\Act}\simeq\Mol_n$ and $(\Mol_n^+)^{\Inert}\simeq\Nest_n[0,\bullet]$.
Under $\Nest_n[0,1]\simeq\SubSpan_n^{\simeq}$ (\lk{lemma.7.1.30}{Lemma\nobreakspace 7.1.30\null }), the space of inert arrows with target $Q$ is $\fib_Q(\subst^{\simeq})=\Occ(Q)$ (\lk{definition.7.1.21}{Definition\nobreakspace 7.1.21\null }).
\end{proof}

\begin{proposition}[Mapping spaces of $\Mol_n^+$]
\label{prop:mocc-plus-mapping-spaces}
For all $P,Q\in\Mol_n^+$,
\[
  \Map_{\Mol_n^+}(P,Q)\;\simeq\;\colim_{(\xi,\theta)\in\Occ(Q)}\Map_{\Mol_n}\bigl(P,\ins(\xi)\bigr).
\]
In particular, evaluating at the initial object $(c_n,\id)\in\Mol_n$ yields an equivalence $\Map_{\Mol_n^+}(c_n,Q)\simeq\Occ(Q)$.
\end{proposition}
\begin{proof}[prf:mocc-plus-mapping-spaces]
By \lk{theorem.7.1.41}{Theorem\nobreakspace 7.1.41\null } and \lk{proposition.A.2.2}{Proposition\nobreakspace A.2.2\null }, $\Stair(\Nest_n)_1\simeq\operatorname{Ar}^{\simeq}(\Mol_n)\times_{\Mol_n^{\simeq}}\SubSpan_n^{\simeq}$.
Taking the fibre over $(P,Q)\in\Mol_n^{\simeq}\times\Mol_n^{\simeq}$ yields the total space over $(\xi,\theta)\in\Occ(Q)$ of $\Map_{\Mol_n}(P,\ins(\xi))$.
By \lk{section*.3056}{Proposition\nobreakspace A.1.9\null \nobreakspace\textup{{\textup  {(i)}}\null }}, this total space is $\colim_{(\xi,\theta)\in\Occ(Q)}\Map_{\Mol_n}(P,\ins(\xi))$.
Since $(c_n,\id)$ is initial in $\Mol_n$, setting $P=c_n$ gives $\Map_{\Mol_n^+}(c_n,Q)\simeq\Occ(Q)$.
\end{proof}

\begin{proposition}[Top generators occur once]
\label{prop:mocc-top-generators-occur-once}
For every $Q\in\Mol_n^+$, the space of inert arrows from $n$-atoms into $Q$ is equivalent to $\Gen_n(Q)$ over $\Map(c_n,Q)$, and for every $e\in\Gen_n(Q)$ the homotopy fibre $\fib_e(\mu_Q)$ is contractible.
\end{proposition}
\begin{proof}[prf:mocc-top-generators-occur-once]
By \lk{section*.657}{Proposition\nobreakspace 7.1.22\null \nobreakspace\textup{{\textup  {(i)}}\null }} and \lk{proposition.3.3.4}{Proposition\nobreakspace 3.3.4\null }, an occurrence $(\xi,\theta)\in\Occ(Q)$ has $\mu_Q(\xi,\theta)\in\im(\gamma_n)$ if and only if $\ins(\xi)$ is an $n$-atom.
In that case $t\colon A\to\ins(\xi)$ is an equivalence by full faithfulness of $\At$ (\lk{theorem.3.3.3}{Theorem\nobreakspace 3.3.3\null }), so $j_\xi\colon S\xrightarrow{\simeq}\subst(\xi)$.
Hence $(\xi,\theta)$ is determined, up to a contractible choice (\lk{section*.88}{Proposition\nobreakspace 1.2.15\null \nobreakspace\textup{{\textup  {(vi)}}\null }}), by the equivalence $\theta j_\xi\colon S\xrightarrow{\simeq}Q$ in $\Mol_n$ and the hole $e=u(a)\in\Gen_n(S)$.
This identifies the space of inert arrows from $n$-atoms into $Q$ with $\Gen_n(Q)$ over $\Map(c_n,Q)$ via $\gamma_n$.
Because $\gamma_n\colon\Gen_n(Q)\to\Map(c_n,Q)$ is a monomorphism (\lk{section*.192}{Lemma\nobreakspace 2.4.21\null \nobreakspace\textup{{\textup  {(ii)}}\null }}), $\fib_e(\mu_Q)\simeq\fib_e(\gamma_n)\simeq\ast$ for every $e\in\Gen_n(Q)$.
\end{proof}

\begin{construction}[The realization functor]
\label{con:mocc-realization}
Work in the universe $\mathcal U_1$ (\lk{convention.1.1.1}{Convention\nobreakspace 1.1.1\null }), where $(\Catn{n},\Act,\Inert)\in\CatInf^{\mathrm{OFS}}$ (\lk{proposition.1.2.15}{Proposition\nobreakspace 1.2.15\null }).
For $a,b\geq0$, restricting an $a$-chain $F_0\to\cdots\to F_a$ in $\Nest_{n,b}$ along $i\mapsto(-1,i)$ produces a diagram $[a]\times[b]\to\Catn{n}$, $(r,i)\mapsto F_r(-1,i)$, whose horizontal edges are the underlying active functors of morphisms of $\Mol_n$ (\lk{lemma.7.1.30}{Lemma\nobreakspace 7.1.30\null }) and whose vertical edges are composites of pushout legs $v_\xi\in\Inert$ (\lk{proposition.7.1.8}{Proposition\nobreakspace 7.1.8\null }).
This defines a morphism $\Nest_n\to\operatorname{Sq}(\Catn{n},\Act,\Inert)$ in $\mathsf{DblCat}^{\mathrm{OF}}_\infty$ (\lk{definition.7.1.38}{Definition\nobreakspace 7.1.38\null }, \lk{proposition.A.2.1}{Proposition\nobreakspace A.2.1\null }).
Applying $\Stair$ and composing with the equivalence $\Stair(\operatorname{Sq}(\Catn{n},\Act,\Inert))\xrightarrow{\simeq}(\Catn{n},\Act,\Inert)$ of \lk{proposition.A.2.3}{Proposition\nobreakspace A.2.3\null } defines the \emph{realization functor}
\[
  \rho_n\colon\bigl(\Mol_n^+,\Act,\Inert\bigr)\longrightarrow\bigl(\Catn{n},\Act,\Inert\bigr)
  \qquad\text{in }\CatInf^{\mathrm{OFS}}.
\]
It sends an object $(P,m_P)\in\Mol_n^+$ to $P$, an active arrow to its underlying active functor, and an inert arrow $(\xi,\theta)$ to $\theta v_\xi$.
\end{construction}

\begin{proposition}[Realization is cartesian over evaluation at the mark]
\label{prop:mocc-realization-cartesian}
For all $(P,m_P),Q\in\Mol_n^+$, the square
\[
  \dg{84}{201.55887pt}{31.03876pt}{31.99435pt}
\]
is cartesian in $\Spa$, where the left vertical map is precomposition with $m_P\colon c_n\actto P$ under $\Map_{\Mol_n^+}(c_n,Q)\simeq\Occ(Q)$ (\lk{proposition.7.1.42}{Proposition\nobreakspace 7.1.42\null }).
\end{proposition}
\begin{proof}[prf:mocc-realization-cartesian]
By \lk{proposition.7.1.42}{Proposition\nobreakspace 7.1.42\null }, the fibre of the left vertical map over $(\xi,\theta)\in\Occ(Q)$ is $\Map_{\Mol_n}(P,\ins(\xi))$, while the fibre of $\ev_{m_P}$ over $y=\mu_Q(\xi,\theta)$ is $\Map_{(\Catn{n})_{c_n/}}((P,m_P),(Q,y))$.
The map between fibres is postcomposition with the inert functor $\theta v_\xi$ (\lk{construction.7.1.44}{Construction\nobreakspace 7.1.44\null }, \lk{section*.657}{Proposition\nobreakspace 7.1.22\null \nobreakspace\textup{{\textup  {(i)}}\null }}), which is an equivalence by \lk{definition.1.2.13}{Definition\nobreakspace 1.2.13\null } and \lk{lemma.1.2.10}{Lemma\nobreakspace 1.2.10\null }.
\end{proof}

\begin{corollary}[$\Nest_n$ as active--inert squares in $\Mol_n^+$]
\label{cor:mocc-squares}
For every $n\geq1$, the unit of \lk{proposition.A.2.3}{Proposition\nobreakspace A.2.3\null } induces an equivalence of double $\infty$-categories
\[
  \Nest_n\xrightarrow{\ \simeq\ }\operatorname{Sq}\bigl(\Mol_n^+,\Act,\Inert\bigr).
\]
Under this equivalence, $\Nest_n[1,1]=\operatorname{Ar}^{\simeq}(\SubSpan_n)$ identifies with the space of commutative squares in $\Mol_n^+$ with horizontal active arrows and vertical inert arrows: a morphism $\phi=(f_S,f_A,f_X)\colon\xi\to\xi'$ of $\SubSpan_n$ corresponds to the square
\[
  \dg{85}{126.27658pt}{33.4676pt}{34.56215pt}
\]
in $\Mol_n^+$.
\end{corollary}
\begin{proof}[prf:mocc-squares]
This follows from $\Nest_n\in\mathsf{DblCat}^{\mathrm{OF}}_\infty$ (\lk{theorem.7.1.41}{Theorem\nobreakspace 7.1.41\null }) and \lk{proposition.A.2.3}{Proposition\nobreakspace A.2.3\null }.
\end{proof}

\begin{convention}[Occurrences in dimension zero]
\label{conv:mocc-dimension-zero}
For $n=0$, set $\Mol_0^+:=\Mol_0\simeq\{\bullet\}$ (\lk{lemma.3.1.18}{Lemma\nobreakspace 3.1.18\null }) with $\Occ(\{\bullet\}):=\ast$, $\mu_{\{\bullet\}}:=\id_\ast$, trivial active--inert factorization system, and realization functor $\rho_0\colon\Mol_0^+\to\Catn{0}=\Spa$ sending $\bullet$ to $\ast$.
\end{convention}

\begin{lemma}[The scalar square is not an occurrence]
\label{lem:mocc-scalar-square-not-occurrence}
Let $n\geq2$, and let $\mathsf b_n\in\Mol_n$ be the walking scalar $n$-cell (\lk{example.3.6.3}{Example\nobreakspace 3.6.3\null }) with unique $n$-generator (mark) $e\colon c_n\actto\mathsf b_n$.
Then there exists a $0$-composite $e\circ_0 e\in\Map(c_n,\mathsf b_n)$ with $\deg_n(e\circ_0 e)=2$ (\lk{definition.2.4.15}{Definition\nobreakspace 2.4.15\null }), whereas every cell in the image of $\mu_{\mathsf b_n}\colon\Occ(\mathsf b_n)\to\Map(c_n,\mathsf b_n)$ (\lk{definition.7.1.21}{Definition\nobreakspace 7.1.21\null }) has top-generator degree at most~$1$.
Consequently,
\[
  \fib_{e\circ_0 e}\bigl(\mu_{\mathsf b_n}\bigr)=\varnothing.
\]
\end{lemma}
\begin{proof}[prf:mocc-scalar-square-not-occurrence]
By \lk{example.3.6.3}{Example\nobreakspace 3.6.3\null }, $(\mathsf b_n)_{\leq n-1}\simeq\Gen_0(\mathsf b_n)\simeq S^{n-1}$ and $\Gen_n(\mathsf b_n)\simeq\{e\}$.
Because $n\geq2$, $S^{n-1}\simeq\Map(c_0,\mathsf b_n)$ (\lk{section*.72}{Lemma\nobreakspace 1.1.29\null \nobreakspace\textup{{\textup  {(iii)}}\null }}) is path-connected, so we may choose a path $\omega\colon e\sigma_0^+\simeq e\sigma_0^-$ in $\Map(c_0,\mathsf b_n)$ (\lk{notation.1.1.10}{Notation\nobreakspace 1.1.10\null }).
For the globular $0$-composite $T:=c_n\circ_0 c_n=c_n\amalg_{c_0}c_n\in\Mol_n$ with active mark $q_T\colon c_n\actto T$ (\lk{section*.483}{Lemma\nobreakspace 5.3.8\null \nobreakspace\textup{{\textup  {(i)}}\null }}), the triple $(e,e,\omega)$ defines a functor $f_\omega\colon T\to\mathsf b_n$ sending both $n$-generators of $T$ to $e$.
Put $e\circ_0 e:=f_\omega\circ q_T\in\Map(c_n,\mathsf b_n)$.
Composing $f_\omega$ with the total-degree functor $\mathsf b_n\to\Bdeloop{n}\N$ (\lk{definition.2.4.15}{Definition\nobreakspace 2.4.15\null }, \lk{lemma.2.4.14}{Lemma\nobreakspace 2.4.14\null }) yields the grading of $T$ assigning weight~$1$ to each of its two $n$-generators, so \lk{lemma.3.4.3}{Lemma\nobreakspace 3.4.3\null } gives $\deg_n(e\circ_0 e)=\deg_1(q_T)=2$.

Now let $(\xi,\theta)\in\Occ(\mathsf b_n)$ with inserted molecule $(X,q_X)=\ins(\xi)\in\Mol_n$, and write $x=\mu_{\mathsf b_n}(\xi,\theta)$.
By \lk{corollary.7.1.9}{Corollary\nobreakspace 7.1.9\null }, the inert substitution inclusion $X\inertto\subst(\xi)\simeq\mathsf b_n$ exhibits $\Gen_n(X)$ as a coproduct summand of $\Gen_n(\mathsf b_n)\simeq\{e\}$, so $\#\Gen_n(X)\leq1$.
By \lk{section*.657}{Proposition\nobreakspace 7.1.22\null \nobreakspace\textup{{\textup  {(i)}}\null }}, $x$ factors as $c_n\xactto[q_X]X\xinertto[j]\mathsf b_n$ where $j=\theta v_\xi$ is inert.
Since $j$ is a computad map (\lk{theorem.2.6.2}{Theorem\nobreakspace 2.6.2\null }), it sends every $n$-generator of $X$ to an $n$-generator of $\mathsf b_n$ (of degree~$1$ in $\mathsf b_n$), so composing $j$ with the total-degree functor $\mathsf b_n\to\Bdeloop{n}\N$ gives the constant weight-$1$ grading on $X$ (\lk{lemma.2.4.14}{Lemma\nobreakspace 2.4.14\null }).
By \lk{lemma.3.4.3}{Lemma\nobreakspace 3.4.3\null }, $\deg_n(x)=\deg_1(q_X)=\#\Gen_n(X)\leq1<2=\deg_n(e\circ_0 e)$.
Therefore $\fib_{e\circ_0 e}(\mu_{\mathsf b_n})=\varnothing$.
\end{proof}

\begin{proposition}[Realization is not full]
\label{prop:mocc-realization-not-full}
For every $n\geq2$, the realization functor $\rho_n\colon\Mol_n^+\to\Catn{n}$ (\lk{construction.7.1.44}{Construction\nobreakspace 7.1.44\null }) is not full.
\end{proposition}
\begin{proof}[prf:mocc-realization-not-full]
By \lk{proposition.7.1.42}{Proposition\nobreakspace 7.1.42\null } and the cartesian realization square with $P=c_n$ (\lk{proposition.7.1.45}{Proposition\nobreakspace 7.1.45\null }), the map
\[
  \rho_n\colon\Map_{\Mol_n^+}(c_n,\mathsf b_n)\longrightarrow\Map(c_n,\mathsf b_n)
\]
identifies with $\mu_{\mathsf b_n}\colon\Occ(\mathsf b_n)\to\Map(c_n,\mathsf b_n)$.
Its fibre over the cell $e\circ_0e$ of \lk{lemma.7.1.48}{Lemma\nobreakspace 7.1.48\null } is empty.
\end{proof}

\begin{remark}[Failure of faithfulness of $\rho_n$]
\label{rem:mocc-plus-fidelity}
For $n\geq3$, the occurrence fibre at the mark of the two-bubble molecule is noncontractible, so $\rho_n$ fails to be a monomorphism on mapping spaces (\lk{corollary.21.1.23}{Corollary\nobreakspace 21.1.23\null }).
Whether $\rho_2\colon\Mol_2^+\to\Catn{2}$ is faithful is left open here.
\end{remark}

\section{Generators occur once}
\label{sec:mocc-occurrences}

This section proves that every $k$-generator of an $n$-molecule occurs once (\lk{theorem.7.2.35}{Theorem\nobreakspace 7.2.35\null }), separately for $k=n$ (\lk{proposition.7.1.43}{Proposition\nobreakspace 7.1.43\null }), $k=n-1$ (\lk{proposition.7.2.25}{Proposition\nobreakspace 7.2.25\null }), and $0\leq k<n-1$ (\lk{proposition.7.2.34}{Proposition\nobreakspace 7.2.34\null }).
The attachment-model inputs enter through the last-row formulas of \lk{section*.179}{Theorem\nobreakspace 2.4.13\null \nobreakspace\textup{{\textup  {(b)}}\null }}, \lk{section*.178}{Theorem\nobreakspace 2.4.13\null \nobreakspace\textup{{\textup  {(a)}}\null }}, and \lk{section*.180}{Theorem\nobreakspace 2.4.13\null \nobreakspace\textup{{\textup  {(c)}}\null }}.
The case $k=n-1$ is separate because these generators are top-dimensional in the rows and their count can change under composition.

\subsection{One-hole lifts and relative support}
\label{sec:mocc-one-hole}

\begin{definition}[One-hole lifts]
\label{def:mocc-one-hole-lifts}
Let $n\geq0$, let $C\in\Catn{n}$, and let $x,y\colon c_n\to C$ be $n$-cells.
Form the pushout in $\Catn{n}$
\[
  C[x^+]:=C\mathop{\amalg}_{\partial c_n}c_n
\]
along $x|_{\partial c_n}\colon\partial c_n\to C$.
Write $x^+\colon c_n\to C[x^+]$ for the pushout leg on $c_n$; for $n=0$, $C[x^+]=C\amalg\ast$.
Let $r_x\colon C[x^+]\to C$ be the functor induced by $\id_C$ and $x$, and let $\deg_{x^+}\colon\Map(c_n,C[x^+])\to\N$ be the additive grading induced by the functor $C[x^+]\to\Bdeloop{n}\N$ sending $C$ to $0$ and $x^+$ to $1$.
The \emph{space of one-hole lifts} of $y$ along $x$ is the homotopy fibre
\[
  \Lift_n(C;x,y):=\fib_y\Bigl(\Map\bigl(c_n,C[x^+]\bigr)_{\deg_{x^+}=1}\xrightarrow{\ (r_x)_*\ }\Map(c_n,C)\Bigr).
\]
\end{definition}

\begin{lemma}[Active--inert factorizations of families]
\label{lem:mocc-family-supports}
Let $n\geq0$, and let $\Fun'([2],\Catn{n})\hookrightarrow\Fun([2],\Catn{n})$ be the full subcategory spanned by composable pairs $(a,j)$ with $a\in\Act$ and $j\in\Inert$.
For every $\infty$-category $L$, restriction along $d^1\colon[1]\to[2]$ induces an equivalence
\[
  \Fun\bigl(L,\Fun'([2],\Catn{n})\bigr)\xrightarrow{\ \simeq\ }\Fun\bigl(L,\Fun([1],\Catn{n})\bigr).
\]
In particular, active--inert factorization in $\Fun(L,\Catn{n})$ is computed pointwise, and the space of pointwise active--inert factorizations of a morphism in $\Fun(L,\Catn{n})$ is contractible.
\end{lemma}
\begin{proof}[prf:mocc-family-supports]
By \lk{section*.88}{Proposition\nobreakspace 1.2.15\null \nobreakspace\textup{{\textup  {(vi)}}\null }} (\lk{proposition.1.2.5}{Proposition\nobreakspace 1.2.5\null }), restriction along $d^1\colon[1]\to[2]$ is an equivalence $\Fun'([2],\Catn{n})\xrightarrow{\simeq}\Fun([1],\Catn{n})$.
Applying $\Fun(L,-)$ yields the equivalence.
\end{proof}

\begin{proposition}[One-hole lifts in a free category are occurrences in the support]
\label{prop:mocc-sub-lifts}
Let $n\geq1$, let $K\in\Cpd_n$ with $C=\Free K$, and let $y\colon c_n\to C$ have intrinsic support $(Q_y,q_y,h)$.
For every space $T\in\Spa$ and every $T$-indexed family $x\colon T\to\Map(c_n,C)$, there is an equivalence $F$ in $\Spa_{/T}$, compatible with base change along maps $T'\to T$,
\[
  \int_{t\in T}\Lift_n\bigl(C;x(t),y\bigr)
  \;\xrightarrow{\ \simeq\ }\;
  \Bigl(T\mathop{\times}_{\Map(c_n,C)}\Map(c_n,Q_y)\Bigr)\mathop{\times}_{\Map(c_n,Q_y)}\Occ(Q_y),
\]
formed along $h_*\colon\Map(c_n,Q_y)\to\Map(c_n,C)$ and $\mu_{Q_y}$.
On a $T$-family of one-hole lifts $\hat y$ with support $\const_T(c_n)\xactto[s]S\xinertto[g]C[x(-)^+]$ and unique $x^+$-generator $\omega\in\Gen_n(S)$, the image $F(\hat y)=(\xi,\theta)$ has host $S$, hole $\omega$, inert map $\bar h:=h\theta\colon\subst(\xi)\inertto\const_T(C)$ satisfying $\bar h j_\xi\simeq r_x g$, and path $h(\mu_{Q_y}(\xi,\theta))\simeq x$ given by the composite $h\theta v_\xi(x_0)\simeq\bar h v_\xi(x_0)\simeq\bar h j_\xi(\omega)\simeq r_x g(\omega)\simeq x$, where $x_0$ is the mark of $\ins(\xi)$.
\end{proposition}
\begin{proof}[prf:mocc-sub-lifts]
Put $M:=\Map(c_n,C)$.
Form the universal pushout in $\Fun(M,\Catn{n})$,
\[
  C[x^+]:=\const(C)\mathop{\amalg}_{\const(\partial c_n)}\const(c_n),
\]
along the tautological boundary map $\const(\partial c_n)\to\const(C)$, where $x$ denotes the tautological $M$-family of $n$-cells of $C$.
It carries the retraction $r_x\colon C[x^+]\to\const(C)$ induced by $\id_C$ and $x$ and the additive degree grading $C[x^+]\to\const(\Bdeloop{n}\N)$.
Applying $\Map(c_n,-)$ and taking the fibre over $\const((y,1))\in\Fun(M,M\times\N)$ defines the functor $x\mapsto\Lift_n(C;x,y)$ in $\Fun(M,\Spa)$.
Since $M$ is a space, $M\simeq M^{\op}$, and the unstraightening of this functor (\lk{proposition.A.1.2}{Proposition\nobreakspace A.1.2\null }) is a map of spaces
\[
  \pi_L\colon L:=\int_{x\in M}\Lift_n(C;x,y)\longrightarrow M.
\]
Pulling back $L$ along every map $x\colon T\to M$ recovers $\int_{t\in T}\Lift_n(C;x(t),y)$ over $T$, while pulling back $h_*\circ\mu_{Q_y}\colon\Occ(Q_y)\to M$ recovers $(T\times_M\Map(c_n,Q_y))\times_{\Map(c_n,Q_y)}\Occ(Q_y)$ over $T$.
It therefore suffices to construct mutually inverse equivalences $F\colon L\to\Occ(Q_y)$ and $G\colon\Occ(Q_y)\to L$ in $\Spa_{/M}$.

\emph{Step~1: maps from $A_{<n}$ to $C$ and to $C[x^+]$ agree.}
Work in $\Fun(M,\Catn{n})$.
An inverse of the equivalence of \lk{lemma.7.2.2}{Lemma\nobreakspace 7.2.2\null } sends $x$ to a family of intrinsic supports
\[
  \const(c_n)\xactto[\ x_0\ ]X\xinertto[\ h_X\ ]\const(C).
\]
Applying $\At\circ\partial$ (\lk{theorem.3.3.3}{Theorem\nobreakspace 3.3.3\null }) yields a family of $n$-atoms $A:=\At(\partial X)$ with mark $a$, counit frame $f\colon A\actto X$, and truncation inclusion $\iota_A\colon A_{<n}\inertto A$.
By \lk{definition.3.3.1}{Definition\nobreakspace 3.3.1\null }, \lk{corollary.2.4.1}{Corollary\nobreakspace 2.4.1\null }, and \lk{proposition.7.1.8}{Proposition\nobreakspace 7.1.8\null }, $b:=h_Xf\iota_A\colon A_{<n}\inertto\const(C)$ is pointwise inert.
Because colimits in $\Fun(M,\Catn{n})$ are computed pointwise, pushout pasting (\cite[{Proposition~7.6.2.40, \href{https://kerodon.net/tag/03FZ}{Tag\nobreakspace 03FZ}}]{Lur18}) yields an equivalence
\[
  C[x^+]\;\simeq\;\const(C)\mathop{\amalg}_{A_{<n}}A.
\]
Write $i\colon\const(C)\to C[x^+]$ and $p\colon A\to C[x^+]$ for its legs and $\tau\colon ib\simeq p\iota_A$ for its gluing path, so that $p(a)\simeq x^+$.
Under this equivalence, $r_x$ is induced by $\id_C$, $h_Xf$, and the constant path at $b$.
Thus $r_xi\simeq\id_C$ and $r_xp\simeq h_Xf$, and these identify $r_x\tau$ with the constant path at $b$.

Since $b$ and $\iota_A$ are pointwise inert, the pushout is realized by a pushout of computads, and $i$ and $p$ are pointwise inert (\lk{theorem.2.6.2}{Theorem\nobreakspace 2.6.2\null }, \lk{lemma.2.1.7}{Lemma\nobreakspace 2.1.7\null }).
The inclusion $\iota_A$ is an equivalence on $(n-1)$-truncations, so $i$ is one as well, and
\[
  \Gen_n(C[x^+])\simeq\const(\Gen_n(K))\amalg\{x^+\}
\]
(\lk{lemma.2.1.7}{Lemma\nobreakspace 2.1.7\null }).
Since $A_{<n}\in\Catn{n-1}$, \lk{section*.72}{Lemma\nobreakspace 1.1.29\null \nobreakspace\textup{{\textup  {(iii)}}\null }} shows that
\[
  i_*\colon\Map(A_{<n},C)\xrightarrow{\ \simeq\ }\Map(A_{<n},C[x^+])
\]
is an equivalence at every point of $M$, with inverse $(r_x)_*$.

\emph{Step~2: construction of $F\colon L\to\Occ(Q_y)$ in $\Spa_{/M}$.}
Pull back the families of Step~1 along $\pi_L$, and work in $\Fun(L,\Catn{n})$ with the tautological section $\hat y\colon\const_L(c_n)\to C[x^+]$ of $x^+$-degree~$1$ and its path $r_x\hat y\simeq\const_L(y)$.
By \lk{lemma.7.2.2}{Lemma\nobreakspace 7.2.2\null }, $\hat y$ has an $L$-family of supports
\[
  \const_L(c_n)\xactto[\ s\ ]S\xinertto[\ g\ ]C[x^+].
\]
Pulling back $\Gen_n(g)\colon\Gen_n(S)\to\Gen_n(C[x^+])$ along the summand $\{x^+\}$ gives a functor $L\to\Spa$ whose value at every point of $L$ is contractible by \lk{lemma.3.4.3}{Lemma\nobreakspace 3.4.3\null }, because $\deg_{x^+}(\hat y)=1$.
Hence this functor is equivalent to $\const_L(\ast)$ and selects a contractibly unique $L$-family of top generators $\omega\in\Gen_n(S)$ with a homotopy $g(\omega)\simeq x^+$.
Both $p$ and the composite of $g$ with the support of $\omega$ support $x^+\simeq p(a)$.
By \lk{lemma.7.2.2}{Lemma\nobreakspace 7.2.2\null }, the support of $\omega$ is therefore an inert family $u\colon A\inertto S$ with $u(a)\simeq\omega$ and a homotopy $gu\simeq p$.
This defines an $L$-family of substitution spans $\xi=(S\xleftarrow{u}A\xrightarrow{f}X)\colon L\to\SubSpan_n^{\simeq}$.

Let $k^-\colon S^-\inertto S$ and $r\colon A_{<n}\inertto S^-$ be its hole-complement family and boundary map (\lk{construction.7.1.7}{Construction\nobreakspace 7.1.7\null }).
Since $gk^-$ is inert and sends no top generator to $x^+$, it factors contractibly uniquely as $gk^-\simeq iw$ with $w\colon S^-\inertto\const_L(C)$ inert (\lk{theorem.2.6.2}{Theorem\nobreakspace 2.6.2\null }, \lk{lemma.2.1.3}{Lemma\nobreakspace 2.1.3\null }).
By \lk{proposition.7.1.8}{Proposition\nobreakspace 7.1.8\null }, $S\simeq S^-\amalg_{A_{<n}}A$ and $\subst(\xi)\simeq S^-\amalg_{A_{<n}}X$.
Under the first equivalence, $g$ consists of the legs $iw$ and $p$ and a gluing path
\[
  \kappa\colon iwr\simeq p\iota_A
  \qquad\text{in }\Map(A_{<n},C[x^+]).
\]
Under the second, $w$, $h_X$, and the gluing path $r_x\kappa\colon wr\simeq b$ define a map $\bar h\colon\subst(\xi)\to\const_L(C)$, which is pointwise inert (\lk{theorem.2.6.2}{Theorem\nobreakspace 2.6.2\null }, \lk{lemma.2.1.7}{Lemma\nobreakspace 2.1.7\null }).
Both $\bar hj_\xi$ and $r_xg$ have legs $w$ and $h_Xf$ and gluing path $r_x\kappa$ on $S^-\amalg_{A_{<n}}A$.
Hence the diagram
\[
  \dg{86}{163.3086pt}{48.32599pt}{43.86916pt}
\]
commutes, and it gives a path $\bar h j_\xi(s)\simeq r_x\hat y\simeq\const_L(y)$.
With this path, $(j_\xi(s),\bar h)$ is a family of active--inert factorizations of $\const_L(y)$, and so is $(\const_L(q_y),\const_L(h))$.
Hence \lk{lemma.7.2.2}{Lemma\nobreakspace 7.2.2\null } provides a contractibly unique equivalence $\theta\colon\subst(\xi)\xrightarrow{\simeq}\const_L(Q_y)$ in $\Fun(L,\Mol_n)$ with $h\theta\simeq\bar h$ over the paths to $y$.
This defines a map $F\colon L\to\Occ(Q_y)$ by $F(\hat y)=(\xi,\theta)$.
By \lk{section*.636}{Proposition\nobreakspace 7.1.10\null \nobreakspace\textup{{\textup  {(iii)}}\null }}, we obtain the path
\[
  h\bigl(\mu_{Q_y}(\xi,\theta)\bigr)=h\bigl(\theta v_\xi(x_0)\bigr)\simeq\bar h\bigl(v_\xi(x_0)\bigr)\simeq\bar h\bigl(j_\xi(\omega)\bigr)\simeq r_x\bigl(g(\omega)\bigr)\simeq x.
\]
Hence $F$ lifts to a morphism in $\Spa_{/M}$ whose base change along every map $T\to M$ satisfies the stated formula.

\emph{Step~3: construction of $G\colon\Occ(Q_y)\to L$ in $\Spa_{/M}$.}
Set $R:=\Occ(Q_y)$ and work in $\Fun(R,\Catn{n})$ with the tautological occurrence $(\xi,\theta)$ and with $x:=h\circ\mu_{Q_y}\colon R\to M$.
By \lk{section*.657}{Proposition\nobreakspace 7.1.22\null \nobreakspace\textup{{\textup  {(i)}}\null }}, the inserted molecule of $\xi$ with the inert map $h\theta v_\xi$ is an intrinsic support of $x$.
By \lk{lemma.7.2.2}{Lemma\nobreakspace 7.2.2\null } and \lk{section*.653}{Lemma\nobreakspace 7.1.19\null \nobreakspace\textup{{\textup  {(i)}}\null }}, we may therefore write $\xi=(S\xleftarrow{u}A\xrightarrow{f}X)$ and $h_X=h\theta v_\xi$ for the families of Step~1 pulled back along $x$.
Let $s$ be the mark of $S$, let $w:=h\theta j_\xi k^-\colon S^-\inertto\const_R(C)$, which is inert by \lk{proposition.7.1.8}{Proposition\nobreakspace 7.1.8\null }, and let $\lambda\colon wr\simeq b$ be the gluing path of $h\theta$ on $\subst(\xi)\simeq S^-\amalg_{A_{<n}}X$.
Define
\[
  g\colon S\simeq S^-\mathop{\amalg}_{A_{<n}}A\inertto C[x^+]
\]
by the legs $iw$ and $p$ and the gluing path $iwr\xrightarrow{\ i\lambda\ }ib\xrightarrow{\ \tau\ }p\iota_A$.
It is pointwise inert (\lk{theorem.2.6.2}{Theorem\nobreakspace 2.6.2\null }, \lk{lemma.2.1.7}{Lemma\nobreakspace 2.1.7\null }) and sends only the top generator $u(a)$ of $S$ to $x^+$, so $\hat y:=g(s)$ has $x^+$-degree~$1$ (\lk{lemma.3.4.3}{Lemma\nobreakspace 3.4.3\null }).
By Step~1, $r_xg$ has legs $w$ and $h_Xf$ and gluing path $\lambda$, so $r_xg\simeq h\theta j_\xi$.
Hence $\hat y$ is equipped with the path $r_x\hat y\simeq h\theta j_\xi(s)\simeq h(q_y)\simeq\const_R(y)$.
This defines $G\colon\Occ(Q_y)\to L$ in $\Spa_{/M}$.

\emph{Step~4: $F$ and $G$ are mutually inverse.}
On $L$, the map $G\circ F$ preserves $(S,s)$, $u$, and the legs $iw$ and $p$ of $g$, and it replaces the gluing path $\kappa$ by $i(r_x\kappa)$ followed by $\tau$.
Since $r_x\tau$ is constant, both paths have image $r_x\kappa$ under $(r_x)_*$, which is an equivalence on $\Map(A_{<n},C[x^+])$ by Step~1.
Hence the two paths are homotopic, and $G\circ F$ recovers $g$ and $\hat y=g(s)$ with its path to $y$.
Thus $G\circ F\simeq\id_L$ in $\Spa_{/M}$.

On $R=\Occ(Q_y)$, we identify each datum produced by $F\circ G$:
\begin{enumerate}[label=\textup{(\alph*)}]
  \item the pair $(s,g)$ constructed by $G$ is a pointwise active--inert factorization of $\hat y$, so \lk{lemma.7.2.2}{Lemma\nobreakspace 7.2.2\null } recovers $(S,s,g)$ up to contractible choice;
  \item under $g$, the pushout leg $A\inertto S$ supports the unique top generator of $S$ over $x^+$, so \lk{lemma.7.2.2}{Lemma\nobreakspace 7.2.2\null } recovers the atomic support $(A,u)$ and hence the span $\xi$;
  \item the map $\bar h$ has legs $w$ and $h_X=h\theta v_\xi$, and its gluing path is the gluing path $\lambda$ of $r_xg$, so $\bar h\simeq h\theta$;
  \item under this equivalence, the path $\bar hj_\xi(s)\simeq y$ is the image under $h$ of $\theta j_\xi(s)\simeq q_y$ followed by $h(q_y)\simeq y$, so the uniqueness in Step~2 recovers $\theta$.
\end{enumerate}
Evaluated at the hole, the equivalence $\bar h\simeq h\theta$ identifies the path of Step~2 to $x$ with $h\theta v_\xi(x_0)=x$.
Hence $F\circ G\simeq\id_{\Occ(Q_y)}$ in $\Spa_{/M}$.
Pulling back $F\colon L\xrightarrow{\simeq}\Occ(Q_y)$ along $x\colon T\to M$ yields the stated equivalence in $\Spa_{/T}$.
\end{proof}

\begin{corollary}[Occurrence fibres are one-hole lifts]
\label{cor:mocc-occurrence-fibres-are-lifts}
Let $n\geq1$.
\begin{enumerate}[label=\textup{(\roman*)}]
  \item\ilb{item:mocc-occurrence-fibres-are-lifts-free}
    For every $K\in\Cpd_n$ with $C=\Free K$ and every pair of $n$-cells $x,y\colon c_n\to C$, where $y$ has intrinsic support $(Q_y,q_y,h)$,
    \[
      \Lift_n(C;x,y)\;\simeq\;\fib_x\bigl(\Map(c_n,Q_y)\xrightarrow{\ h_*\ }\Map(c_n,C)\bigr)\mathop{\times}_{\Map(c_n,Q_y)}\Occ(Q_y).
    \]
  \item\ilb{item:mocc-occurrence-fibres-are-lifts-molecule}
    For every $(Y,q)\in\Mol_n$ and every $n$-cell $x\colon c_n\to Y$,
    \[
      \fib_x(\mu_Y)\;\simeq\;\Lift_n(Y;x,q).
    \]
\end{enumerate}
\end{corollary}
\begin{proof}[prf:mocc-occurrence-fibres-are-lifts]
Taking $T=\ast$ in \lk{proposition.7.2.3}{Proposition\nobreakspace 7.2.3\null } gives~\lk{section*.689}{\textup{{\textup  {(i)}}\null }}.
For $(Y,q)\in\Mol_n$, taking $C=Y$ and $y=q$ gives $Q_q=Y$ and $h=\id_Y$, so~\lk{section*.689}{\textup{{\textup  {(i)}}\null }} simplifies to~\lk{section*.690}{\textup{{\textup  {(ii)}}\null }}.
\end{proof}

\begin{notation}[Identity-extended generator maps]
\label{not:mocc-identity-extended-generators}
For $n\geq0$, $K\in\Cpd_n$ with $C=\Free K$, and $0\leq k\leq n$, write
\[
  \gamma_k:=(\walkingid^{n-k})^*\circ\gamma_{K,k}\colon\Gen_k(K)\longrightarrow\Map(c_n,C)
\]
for the identity-extended $k$-generator map (\lk{definition.2.1.8}{Definition\nobreakspace 2.1.8\null }), writing $\gamma_{C,k}$ when $C$ is to be specified.
\end{notation}

\begin{corollary}[Generator families of one-hole lifts]
\label{cor:mocc-generator-lift-families}
Let $n\geq1$, let $K\in\Cpd_n$ with $C=\Free K$, let $y\colon c_n\to C$ have intrinsic support $(Q_y,q_y,h)$, and let $0\leq k\leq n$.
With $\gamma_k\colon\Gen_k(K)\to\Map(c_n,C)$ as in \lk{notation.7.2.5}{Notation\nobreakspace 7.2.5\null }, the map of \lk{proposition.7.2.3}{Proposition\nobreakspace 7.2.3\null } induces an equivalence in $\Spa_{/\Gen_k(K)}$
\[
  \int_{e\in\Gen_k(K)}\Lift_n\bigl(C;\gamma_k(e),y\bigr)\;\xrightarrow{\ \simeq\ }\;\Gen_k(Q_y)\mathop{\times}_{\Map(c_n,Q_y)}\Occ(Q_y).
\]
\end{corollary}
\begin{proof}[prf:mocc-generator-lift-families]
Because $h\colon Q_y\inertto C$ is inert, it realizes a computad map $\Gen(Q_y)\to K$ (\lk{theorem.2.6.2}{Theorem\nobreakspace 2.6.2\null }).
Hence the square comparing $\gamma_{\Gen(Q_y),k}\colon\Gen_k(Q_y)\to\Map(c_k,Q_y)$ with $\gamma_{K,k}\colon\Gen_k(K)\to\Map(c_k,C)$ along $h$ is cartesian (\lk{lemma.2.6.6}{Lemma\nobreakspace 2.6.6\null }).
Because $\walkingid^{n-k}\colon c_n\actto c_k$ is active (\lk{section*.91}{Corollary\nobreakspace 1.2.16\null \nobreakspace\textup{{\textup  {(ii)}}\null }}), active--inert orthogonality (\lk{proposition.1.2.15}{Proposition\nobreakspace 1.2.15\null }) makes the square comparing $(\walkingid^{n-k})^*$ along $h$ cartesian as well.
Pasting both cartesian squares yields $\Gen_k(K)\times_{\Map(c_n,C)}\Map(c_n,Q_y)\simeq\Gen_k(Q_y)$, so applying \lk{proposition.7.2.3}{Proposition\nobreakspace 7.2.3\null } to $T=\Gen_k(K)$ and $x=\gamma_k$ gives the equivalence in $\Spa_{/\Gen_k(K)}$.
\end{proof}

\begin{lemma}[Degree one of a space-indexed family of attachments]
\label{lem:mocc-family-linear-attachment}
Let $d\geq1$, let $B\in\Catn{d}$, let $E\in\Spa$, and let $x\colon E\to\Map(c_d,B)$.
For each $e\in E$, write $x_e:=x(e)$, and let $B[(x_e^+)_{e\in E}]$ be the cell attachment along $e\mapsto x_e|_{\partial c_d}$ (\lk{definition.2.1.1}{Definition\nobreakspace 2.1.1\null }), with attached $d$-cells $x_e^+$ parallel to $x_e$.
Then there is a natural equivalence over $E$ and $\Map(c_d,B)$,
\[
  \Map\bigl(c_d,B[(x_e^+)_{e\in E}]\bigr)_{\deg=1}
  \;\simeq\;
  \int_{e\in E}\Map\bigl(c_d,B[x_e^+]\bigr)_{\deg_{x_e^+}=1},
\]
and the degree-$0$ subspace is $\Map(c_d,B)$.
\end{lemma}
\begin{proof}[prf:mocc-family-linear-attachment]
Apply \lk{section*.178}{Theorem\nobreakspace 2.4.13\null \nobreakspace\textup{{\textup  {(a)}}\null }} with attaching map $e\mapsto x_e|_{\partial c_d}$.
The retraction to $B$ sends the generator $x_e^+$ to $x_e$, and each single-cell attachment has the same retraction by restriction.
Thus the equivalence in degree $1$ is over $E$ and $\Map(c_d,B)$.
The empty family gives the assertion in degree $0$.
\end{proof}

\subsection{Graded-necklace bead collapse and codimension-one generators}
\label{sec:mocc-penultimate}

To compute one-hole lift fibres in all dimensions, we study the degree-forgetting functor $\operatorname{fgt}\colon\cJ_{(\vec d,1)}\to\cJ_{\vec d}$ between finite posets of normalized graded necklaces (\lk{construction.7.2.9}{Construction\nobreakspace 7.2.9\null }) and prove its fibre cofinality (\lk{lemma.7.2.12}{Lemma\nobreakspace 7.2.12\null }) and bead-collapse formula (\lk{proposition.7.2.17}{Proposition\nobreakspace 7.2.17\null }).
For $n\geq2$, specializing to the partial last row of an $n$-endomorphism attachment (\lk{proposition.7.2.23}{Proposition\nobreakspace 7.2.23\null }) settles the codimension-one case $k=n-1$ for molecules with $n$-generators, and the remaining molecules reduce to dimension $n-1$ (\lk{proposition.7.2.25}{Proposition\nobreakspace 7.2.25\null }).

\begin{notation}[Chain--cut coordinates of a graded necklace]
\label{not:mocc-chain-cut-coordinates}
Let $E_{\mathrm{top}}$ be a finite set, let $\vec d\in\N^{E_{\mathrm{top}}}\setminus\{0\}$, and set $\widetilde E:=E_{\mathrm{top}}\amalg\{\epsilon\}$.
The projection $\pi\colon\N^{\widetilde E}=\N^{E_{\mathrm{top}}}\times\N\to\N^{E_{\mathrm{top}}}$, $(x,a)\mapsto x$, induces $\pi\colon G_{\N^{\widetilde E}}\to G_{\N^{E_{\mathrm{top}}}}$ and $\pi_*\colon\cC_{(\vec d,1)}\to\cC_{\vec d}$ (\lk{notation.2.4.7}{Notation\nobreakspace 2.4.7\null }).
For every finite set $E$ and every $\vec e\in\N^E\setminus\{0\}$, let $\cP_{\vec e}$ be the chain--cut poset of \lk{definition.6.2.1}{Definition\nobreakspace 6.2.1\null }.
For each $J=(T,\alpha)\in\cJ_{\vec e}$ with $T=\Delta^{m_1}\vee\cdots\vee\Delta^{m_b}$ ($b\geq1$, and for each $1\leq t\leq b$, $m_t\geq1$), set $r_0:=0$, for each $1\leq t\leq b$ set $r_t:=\sum_{q=1}^t m_q$, and put $N:=r_b$.
Write $\operatorname{Ch}(J)=\{0=v_0<v_1<\cdots<v_N=\vec e\}$ for its cumulative vertex chain and $\operatorname{Jt}(J)=\{v_{r_0},v_{r_1},\ldots,v_{r_b}\}$ for its wedge-joint subset, and for each $0\leq s\leq b$, set $\vec w_s:=v_{r_s}$ (\lk{section*.569}{Lemma\nobreakspace 6.2.2\null \nobreakspace\textup{{\textup  {(i)}}\null }}).
\end{notation}

\begin{construction}[Normalization and degree forgetting]
\label{con:mocc-degree-forgetting}
Let $E_{\mathrm{top}}$, $\vec d$, $\widetilde E$, and $\pi_*$ be as in \lk{notation.7.2.8}{Notation\nobreakspace 7.2.8\null }.
For every finite set $E$ and every $\vec e\in\N^E\setminus\{0\}$, write $\iota_E\colon\cJ_{\vec e}\hookrightarrow\cC_{\vec e}$ for the full inclusion and $\nu_E\colon\cC_{\vec e}\to\cJ_{\vec e}$ for the functor contracting all zero-labelled edges of each bead and omitting every bead whose edges are all zero-labelled, together with the surjective natural transformation $\mathrm{u}_E\colon\id_{\cC_{\vec e}}\Rightarrow\iota_E\nu_E$.
Define the \emph{degree-forgetting functor}
\[
  \operatorname{fgt}:=\nu_{E_{\mathrm{top}}}\circ\pi_*\circ\iota_{\widetilde E}\colon\cJ_{(\vec d,1)}\longrightarrow\cJ_{\vec d}.
\]
For every $J\in\cJ_{\vec d}$ and every $\widetilde K\in\cJ_{(\vec d,1)}$ with $J\leq\operatorname{fgt}(\widetilde K)$, write
\[
  \operatorname{Sl}(J,\widetilde K):=\bigl\{\widetilde J\in\operatorname{fgt}^{-1}(J):\widetilde J\leq\widetilde K\bigr\}
\]
for the corresponding slice subposet of the fibre $\operatorname{fgt}^{-1}(J)$.
\end{construction}

\begin{lemma}[Normalization is left adjoint to inclusion]
\label{lem:mocc-normalization-adjunction}
Let $E_{\mathrm{top}}$ and $\vec d$ be as in \lk{notation.7.2.8}{Notation\nobreakspace 7.2.8\null }, with the functors $\iota_E,\nu_E,\operatorname{fgt}$ and transformations $\mathrm{u}_E$ of \lk{construction.7.2.9}{Construction\nobreakspace 7.2.9\null }.
\begin{enumerate}[label=\textup{(\roman*)}]
  \item\ilb{item:mocc-normalization-adjunction-unit}
    For every finite set $E$ and every $\vec e\in\N^E\setminus\{0\}$, the transformation $\mathrm{u}_E\colon\id_{\cC_{\vec e}}\Rightarrow\iota_E\nu_E$ exhibits an adjunction $\nu_E\dashv\iota_E$ with $\nu_E\iota_E=\id_{\cJ_{\vec e}}$, and we have $\nu_{E_{\mathrm{top}}}\circ\pi_*=\operatorname{fgt}\circ\nu_{\widetilde E}\colon\cC_{(\vec d,1)}\to\cJ_{\vec d}$.
  \item\ilb{item:mocc-normalization-adjunction-induced}
    Let $V\to G_{\N^{E_{\mathrm{top}}}}$ and $\widetilde V\to G_{\N^{\widetilde E}}$ be degeneracy-invariant graded simplicial spaces (\lk{definition.2.4.8}{Definition\nobreakspace 2.4.8\null }), and let $r\colon\widetilde V\to V$ be a morphism over $\pi\colon G_{\N^{\widetilde E}}\to G_{\N^{E_{\mathrm{top}}}}$.
    Then the restriction of $r$ to $\cC_{(\vec d,1)}^{\op}$ corresponds uniquely under normalization to a natural transformation
    \[
      \widehat r\colon\widetilde V|_{\cJ_{(\vec d,1)}^{\op}}\Longrightarrow(\operatorname{fgt}^{\op})^*\bigl(V|_{\cJ_{\vec d}^{\op}}\bigr)
      \qquad\text{in }\Fun\bigl(\cJ_{(\vec d,1)}^{\op},\Spa\bigr)_{/V_0\times V_0}.
    \]
\end{enumerate}
\end{lemma}
\begin{proof}[prf:mocc-normalization-adjunction]
\emph{Assertion~\lk{section*.694}{\textup{{\textup  {(i)}}\null }}.}
The normalization adjunction and its unit are those of \lk{section*.173}{Lemma\nobreakspace 2.4.10\null \nobreakspace\textup{{\textup  {(a)}}\null }}.
Both composites $\nu_{E_{\mathrm{top}}}\circ\pi_*$ and $\operatorname{fgt}\circ\nu_{\widetilde E}\colon\cC_{(\vec d,1)}\to\cJ_{\vec d}$ contract every edge with zero $E_{\mathrm{top}}$-label and omit every bead whose edges all have zero $E_{\mathrm{top}}$-label, so $\nu_{E_{\mathrm{top}}}\circ\pi_*=\operatorname{fgt}\circ\nu_{\widetilde E}$.

\emph{Assertion~\lk{section*.695}{\textup{{\textup  {(ii)}}\null }}.}
The morphism $r\colon\widetilde V\to V$ over $\pi$ defines $\widetilde r\colon\widetilde V\Rightarrow(\pi_*^{\op})^*V$ in $\Fun(\cC_{(\vec d,1)}^{\op},\Spa)_{/V_0\times V_0}$.
By \lk{section*.173}{Lemma\nobreakspace 2.4.10\null \nobreakspace\textup{{\textup  {(a)}}\null }} and \lk{equation.2.2}{Equation\nobreakspace 2.2\null }, the normalization units induce equivalences $(\nu_{\widetilde E}^{\op})^*(\widetilde V|_{\cJ_{(\vec d,1)}^{\op}})\xrightarrow{\simeq}\widetilde V$ and $(\nu_{E_{\mathrm{top}}}^{\op})^*(V|_{\cJ_{\vec d}^{\op}})\xrightarrow{\simeq}V$.
Since $\nu_{\widetilde E}\dashv\iota_{\widetilde E}$ has invertible counit $\nu_{\widetilde E}\iota_{\widetilde E}=\id$, the opposite adjunction $\iota_{\widetilde E}^{\op}\dashv\nu_{\widetilde E}^{\op}$ has invertible unit, so precomposition yields an adjunction $(\nu_{\widetilde E}^{\op})^*\dashv(\iota_{\widetilde E}^{\op})^*$ with invertible unit $\id\Rightarrow(\iota_{\widetilde E}^{\op})^*(\nu_{\widetilde E}^{\op})^*$.
Hence the left adjoint $(\nu_{\widetilde E}^{\op})^*$ is fully faithful, so under $\nu_{E_{\mathrm{top}}}^{\op}\circ\pi_*^{\op}=\operatorname{fgt}^{\op}\circ\nu_{\widetilde E}^{\op}$ the map $\widetilde r$ corresponds uniquely to $\widehat r\colon\widetilde V|_{\cJ_{(\vec d,1)}^{\op}}\Rightarrow(\operatorname{fgt}^{\op})^*(V|_{\cJ_{\vec d}^{\op}})$ over $V_0\times V_0$.
\end{proof}

\begin{lemma}[Fibres of degree forgetting are linear zigzags]
\label{lem:mocc-degree-forgetting-fibres}
Let $E_{\mathrm{top}}$ and $\vec d$ be as in \lk{notation.7.2.8}{Notation\nobreakspace 7.2.8\null }, with its chain--cut coordinates and the degree-forgetting functor $\operatorname{fgt}\colon\cJ_{(\vec d,1)}\to\cJ_{\vec d}$ of \lk{construction.7.2.9}{Construction\nobreakspace 7.2.9\null }.
Under the chain--cut poset isomorphisms $\cJ_{(\vec d,1)}\cong\cP_{(\vec d,1)}$ and $\cJ_{\vec d}\cong\cP_{\vec d}$ of \lk{section*.569}{Lemma\nobreakspace 6.2.2\null \nobreakspace\textup{{\textup  {(i)}}\null }}, for every $(\widetilde W,\widetilde C)\in\cP_{(\vec d,1)}$ we have $\operatorname{fgt}(\widetilde W,\widetilde C)=(\pi(\widetilde W),\pi(\widetilde C))$.
For every $J=(W,C)\in\cJ_{\vec d}$ with $b$ beads of lengths $m_1,\ldots,m_b$, the fibre $\operatorname{fgt}^{-1}(J)$ is the height-$1$ bipartite linear zigzag formed by the $b$ zigzags
\[
  \mathrm{jt}_{t-1}\to u_{t,0}\leftarrow e_{t,1}\to u_{t,1}\leftarrow\cdots\leftarrow e_{t,m_t}\to u_{t,m_t}\leftarrow\mathrm{jt}_t
  \qquad(1\leq t\leq b),
\]
joined at $\mathrm{jt}_1,\ldots,\mathrm{jt}_{b-1}$, where:
\begin{enumerate}[label=\textup{(\arabic*)}]
  \item\ilb{item:mocc-degree-forgetting-fibres-joint} for each $0\leq s\leq b$, $\mathrm{jt}_s$ wedges a pure-$\epsilon$ bead $\Delta^1$ at $\vec w_s$;
  \item\ilb{item:mocc-degree-forgetting-fibres-edge} for each $1\leq t\leq b$ and each $1\leq i\leq m_t$, $e_{t,i}$ places $\epsilon$-degree~$1$ on the $i$-th edge of bead~$t$;
  \item\ilb{item:mocc-degree-forgetting-fibres-insert} for each $1\leq t\leq b$ and each $0\leq j\leq m_t$, $u_{t,j}$ inserts a pure-$\epsilon$ edge into bead~$t$ at slot $j+1$.
\end{enumerate}
\end{lemma}
\begin{proof}[prf:mocc-degree-forgetting-fibres]
By \lk{section*.569}{Lemma\nobreakspace 6.2.2\null \nobreakspace\textup{{\textup  {(i)}}\null }}, for every finite set $E$ and every $\vec e\in\N^E\setminus\{0\}$, we have $\cJ_{\vec e}\cong\cP_{\vec e}$, with order $(W,C)\leq(W',C')$ if and only if $W\subseteq W'$ and $C'\subseteq C$ (\lk{definition.6.2.1}{Definition\nobreakspace 6.2.1\null }).
Take $\widetilde J=(\widetilde W,\widetilde C)\in\cJ_{(\vec d,1)}$.
As the second coordinate of $\widetilde W$ increases from $0$ at $(0,0)$ to $1$ at $(\vec d,1)$, there is a unique jump edge $(x_-,0)\to(x_+,1)$ with $x_-\leq x_+$, and every other edge has $\epsilon$-label~$0$ and therefore non-zero $E_{\mathrm{top}}$-label.
\begin{enumerate}[label=\textup{(\alph*)}]
  \item If $x_-<x_+$, then $\pi_*(\widetilde J)$ has no zero-labelled edges, so $\operatorname{fgt}(\widetilde J)=\pi_*(\widetilde J)$ has vertex chain $\pi(\widetilde W)$ and wedge-joint set $\pi(\widetilde C)$.
  \item If $x_-=x_+=v$, then $(v,0)\to(v,1)$ is the unique edge contracted by $\nu_{E_{\mathrm{top}}}$ on $\pi_*(\widetilde J)$.
  When both $(v,0)$ and $(v,1)$ lie in $\widetilde C$, this edge forms a length-$1$ bead omitted by $\nu_{E_{\mathrm{top}}}$; the vertex $v$ therefore remains a wedge joint or outer endpoint, so $v\in\operatorname{Jt}(\operatorname{fgt}(\widetilde J))=\pi(\widetilde C)$.
  When exactly one of $(v,0)$ and $(v,1)$ lies in $\widetilde C$, contracting $(v,0)\to(v,1)$ inside its bead of length at least~$2$ keeps $v$ as an endpoint of that bead, so $v\in\operatorname{Jt}(\operatorname{fgt}(\widetilde J))=\pi(\widetilde C)$.
  When neither lies in $\widetilde C$, contracting $(v,0)\to(v,1)$ produces an interior vertex $v$ of its bead, so $v\notin\operatorname{Jt}(\operatorname{fgt}(\widetilde J))=\pi(\widetilde C)$.
\end{enumerate}
Hence $\operatorname{fgt}(\widetilde W,\widetilde C)=(\pi(\widetilde W),\pi(\widetilde C))$ in all cases.

Fix $J=(W,C)\in\cJ_{\vec d}$ with $W=\{0=v_0<\cdots<v_N=\vec d\}$ and $C=\{v_{r_0},\ldots,v_{r_b}\}$.
An object $\widetilde J=(\widetilde W,\widetilde C)\in\operatorname{fgt}^{-1}(J)$ satisfies $\pi(\widetilde W)=W$ and $\pi(\widetilde C)=C$, which leaves two possibilities:
\begin{enumerate}[label=\textup{(\arabic*)}]
  \item for some $1\leq t\leq b$ and $1\leq i\leq m_t$, $\widetilde W=\widetilde W(e_{t,i}):=\{(v_0,0),\ldots,(v_{r_{t-1}+i-1},0),(v_{r_{t-1}+i},1),\ldots,(v_N,1)\}$; on $\widetilde W$, the projection $\pi$ is bijective and uniquely determines $\widetilde C(e_{t,i})$, which defines $e_{t,i}$;
  \item for some $0\leq l\leq N$, $\widetilde W=\widetilde W_l:=\{(v_0,0),\ldots,(v_l,0),(v_l,1),\ldots,(v_N,1)\}$, on which $\pi(\widetilde C)=C$ determines $\widetilde C$ away from $v_l$ and constrains $B:=\widetilde C\cap\{(v_l,0),(v_l,1)\}$ as follows:
  \begin{enumerate}[label=\textup{(\alph*)}]
    \item if $v_l\notin C$, then $l=r_{t-1}+j$ for unique $1\leq t\leq b$ and $1\leq j<m_t$, and $B=\varnothing$, which defines the unique object $u_{t,j}$;
    \item if $l=0$, then $\vec w_0=0$ and $(0,0)\in B$, so $B=\{(0,0),(0,1)\}$ defines $\mathrm{jt}_0$ and $B=\{(0,0)\}$ defines $u_{1,0}$;
    \item if $l=N$, then $\vec w_b=\vec d$ and $(\vec d,1)\in B$, so $B=\{(\vec d,0),(\vec d,1)\}$ defines $\mathrm{jt}_b$ and $B=\{(\vec d,1)\}$ defines $u_{b,m_b}$;
    \item if $l=r_s$ for some $1\leq s\leq b-1$, then $B\neq\varnothing$, so $B=\{(\vec w_s,0),(\vec w_s,1)\}$ defines $\mathrm{jt}_s$, $B=\{(\vec w_s,1)\}$ defines $u_{s,m_s}$, and $B=\{(\vec w_s,0)\}$ defines $u_{s+1,0}$.
  \end{enumerate}
\end{enumerate}
Among these objects, for every $1\leq t\leq b$, every $1\leq i\leq m_t$, and every $0\leq l\leq N$, we have $\widetilde W(e_{t,i})\subseteq\widetilde W_l$ if and only if $l=r_{t-1}+i-1$ or $l=r_{t-1}+i$, and for $(\widetilde W_l,\widetilde C')$ of type~\textup{(2)}, the condition $\widetilde C'\subseteq\widetilde C(e_{t,i})$ selects $u_{t,i-1}$ when $l=r_{t-1}+i-1$ and $u_{t,i}$ when $l=r_{t-1}+i$.
For every $0\leq s\leq b$, among objects $(\widetilde W_{r_s},\widetilde C)$ and $(\widetilde W_{r_s},\widetilde C')$ with common chain $\widetilde W_{r_s}$, the condition $\widetilde C'\subseteq\widetilde C$ yields $\mathrm{jt}_0\leq u_{1,0}$ (when $s=0$), $\mathrm{jt}_b\leq u_{b,m_b}$ (when $s=b$), and $u_{s,m_s}\geq\mathrm{jt}_s\leq u_{s+1,0}$ (when $1\leq s\leq b-1$).
No other non-identity relations exist, which establishes the displayed height-$1$ linear zigzag.
\end{proof}

\begin{lemma}[The fibres of degree forgetting are cofinal]
\label{lem:mocc-degree-forgetting-cofinal}
Let $E_{\mathrm{top}}$ and $\vec d$ be as in \lk{notation.7.2.8}{Notation\nobreakspace 7.2.8\null }, with the degree-forgetting functor $\operatorname{fgt}\colon\cJ_{(\vec d,1)}\to\cJ_{\vec d}$ of \lk{construction.7.2.9}{Construction\nobreakspace 7.2.9\null }.
For every $J\in\cJ_{\vec d}$, the fibre inclusion $\iota_J\colon(\operatorname{fgt}^{-1}(J))^{\op}\hookrightarrow(\operatorname{fgt}^{\op})_{/J}$ is cofinal.
\end{lemma}
\begin{proof}[prf:mocc-degree-forgetting-cofinal]
Let $J=(W,C)\in\cJ_{\vec d}$ and let $\widetilde K=(\widetilde W',\widetilde C')\in\cJ_{(\vec d,1)}$ satisfy $J\leq\operatorname{fgt}(\widetilde K)$, that is, $W\subseteq\pi(\widetilde W')$ and $\pi(\widetilde C')\subseteq C$ (\lk{lemma.7.2.11}{Lemma\nobreakspace 7.2.11\null }).
Write $W=\{0=v_0<\cdots<v_N=\vec d\}$ and $C=\{v_{r_0},\ldots,v_{r_b}\}$.
In chain--cut coordinates (\lk{lemma.7.2.11}{Lemma\nobreakspace 7.2.11\null }), each object $e_{t,i}$ ($1\leq t\leq b$, $1\leq i\leq m_t$) has vertex chain $\widetilde W(e_{t,i}):=\{(v_0,0),\ldots,(v_{r_{t-1}+i-1},0),(v_{r_{t-1}+i},1),\ldots,(v_N,1)\}$ and wedge-joint set $\widetilde C(e_{t,i}):=\{(v_r,0):v_r\in C,\,r<r_{t-1}+i\}\cup\{(v_r,1):v_r\in C,\,r\geq r_{t-1}+i\}$, while every object $\mathrm{jt}_s$ or $u_{t,j}$ has vertex chain $\widetilde W_q:=\{(v_0,0),\ldots,(v_q,0),(v_q,1),\ldots,(v_N,1)\}$ for a unique $0\leq q\leq N$.
Let $(x_-,0)\to(x_+,1)$ be the unique jump edge of $\widetilde K$.
Because $W\subseteq\pi(\widetilde W')$ lies inside a totally ordered chain with no elements strictly between $x_-$ and $x_+$, there are two exhaustive cases for $\widetilde J=(\widetilde W,\widetilde C)\in\operatorname{fgt}^{-1}(J)$ to satisfy $\widetilde W\subseteq\widetilde W'$ and $\widetilde C'\subseteq\widetilde C$.

\emph{Case~1: no $v_l\in W$ has both $(v_l,0)$ and $(v_l,1)$ in $\widetilde W'$.}
Equivalently, either $x_-<x_+$, or $x_-=x_+\notin W$.
Then there is a unique index $l\in\{1,\ldots,N\}$ with $v_{l-1}\leq x_-\leq x_+\leq v_l$; write $l=r_{t-1}+i$ ($1\leq t\leq b$, $1\leq i\leq m_t$).
For every $0\leq r\leq N$, we have $v_r\leq x_-$ if and only if $r\leq l-1$, and $v_r\geq x_+$ if and only if $r\geq l$.
Hence no chain $\widetilde W_q$ lies in $\widetilde W'$, and $\widetilde W(e_{t',i'})\subseteq\widetilde W'$ holds only for $e_{t,i}$.
For every $(x,a)\in\widetilde C'$, we have $x=v_r\in C$, with $r\leq l-1$ if $a=0$ and $r\geq l$ if $a=1$, so $(x,a)\in\widetilde C(e_{t,i})$.
Thus $\operatorname{Sl}(J,\widetilde K)=\{e_{t,i}\}$ has cardinality~$1$.

\emph{Case~2: $x_-=x_+=v_l\in W$ for a unique $0\leq l\leq N$.}
The objects of $\operatorname{fgt}^{-1}(J)$ satisfying $\widetilde W\subseteq\widetilde W'$ are those with vertex chain $\widetilde W_l$, together with the object $e_{t,i}$ satisfying $r_{t-1}+i=l$ when $l\geq1$, and the object $e_{t',i'}$ satisfying $r_{t'-1}+i'-1=l$ when $l\leq N-1$.
For every such candidate $\widetilde J$, away from $v_l$ every $(x,a)\in\widetilde C'$ belongs to $\widetilde C(\widetilde J)$, so $\widetilde J\in\operatorname{Sl}(J,\widetilde K)$ holds if and only if $A:=\widetilde C'\cap\{(v_l,0),(v_l,1)\}\subseteq\widetilde C(\widetilde J)$.
We evaluate $\operatorname{Sl}(J,\widetilde K)$ according to the position of $v_l$:
\begin{enumerate}[label=\textup{(\alph*)}]
  \item if $v_l\notin C$, then $l=r_{t-1}+j$ for unique $1\leq t\leq b$ and $1\leq j<m_t$, and $\pi(\widetilde C')\subseteq C$ forces $A=\varnothing$, so $\operatorname{Sl}(J,\widetilde K)=(e_{t,j}\to u_{t,j}\leftarrow e_{t,j+1})$ has cardinality~$3$;
  \item if $l=0$, then $(0,0)\in\widetilde C'$, so $A=\{(0,0),(0,1)\}$ gives $\operatorname{Sl}(J,\widetilde K)=\{\mathrm{jt}_0\}$ (cardinality~$1$) and $A=\{(0,0)\}$ gives $\operatorname{Sl}(J,\widetilde K)=(\mathrm{jt}_0\to u_{1,0}\leftarrow e_{1,1})$ (cardinality~$3$);
  \item if $l=N$, then $(\vec d,1)\in\widetilde C'$, so $A=\{(\vec d,0),(\vec d,1)\}$ gives $\operatorname{Sl}(J,\widetilde K)=\{\mathrm{jt}_b\}$ (cardinality~$1$) and $A=\{(\vec d,1)\}$ gives $\operatorname{Sl}(J,\widetilde K)=(e_{b,m_b}\to u_{b,m_b}\leftarrow\mathrm{jt}_b)$ (cardinality~$3$);
  \item if $l=r_s$ for some $1\leq s\leq b-1$, the four subsets $A\subseteq\{(\vec w_s,0),(\vec w_s,1)\}$ yield the slices
  \begin{equations*}[rL]
    A=\{(\vec w_s,0),(\vec w_s,1)\} &\Longrightarrow \operatorname{Sl}(J,\widetilde K)=\{\mathrm{jt}_s\}\quad(\text{cardinality }1),\\
    A=\{(\vec w_s,1)\} &\Longrightarrow \operatorname{Sl}(J,\widetilde K)=(e_{s,m_s}\to u_{s,m_s}\leftarrow\mathrm{jt}_s)\quad(\text{cardinality }3),\\
    A=\{(\vec w_s,0)\} &\Longrightarrow \operatorname{Sl}(J,\widetilde K)=(\mathrm{jt}_s\to u_{s+1,0}\leftarrow e_{s+1,1})\quad(\text{cardinality }3),\\
    A=\varnothing &\Longrightarrow \operatorname{Sl}(J,\widetilde K)=(e_{s,m_s}\to u_{s,m_s}\leftarrow\mathrm{jt}_s\to u_{s+1,0}\leftarrow e_{s+1,1})\quad(\text{cardinality }5).
  \end{equations*}
\end{enumerate}
Each displayed slice $\operatorname{Sl}(J,\widetilde K)$ of cardinality~$1$ or~$3$ has a terminal element and is therefore weakly contractible.
Each slice of cardinality~$5$ has height~$1$, and its four nonidentity arrows form a path through its five objects, so its nerve is a subdivided interval and hence weakly contractible.
For every $\widetilde K\in(\operatorname{fgt}^{\op})_{/J}$, the comma category $((\operatorname{fgt}^{-1}(J))^{\op})_{\widetilde K/}$ is isomorphic to $\operatorname{Sl}(J,\widetilde K)^{\op}$ and hence weakly contractible, so Quillen's Theorem~A (\lk{section*.3052}{Proposition\nobreakspace A.1.3\null \nobreakspace\textup{{\textup  {(i)}}\null }}) proves that $\iota_J$ is cofinal.
\end{proof}

\begin{hypothesis}[Bead-collapse hypotheses]
\label{hyp:mocc-bead-collapse}
Let $E_{\mathrm{top}}$, $\vec d$, $\widetilde E$, and $\pi\colon G_{\N^{\widetilde E}}\to G_{\N^{E_{\mathrm{top}}}}$ be as in \lk{notation.7.2.8}{Notation\nobreakspace 7.2.8\null }.
Let $V\to G_{\N^{E_{\mathrm{top}}}}$ and $\widetilde V\to G_{\N^{\widetilde E}}$ be degeneracy-invariant graded simplicial spaces (\lk{definition.2.4.8}{Definition\nobreakspace 2.4.8\null }), and let $r\colon\widetilde V\to V$ be a morphism over $\pi$ restricting to an equivalence $\widetilde V_{\deg_\epsilon=0}\xrightarrow{\simeq}V$ in $\Fun(\Delta^{\op},\Spa)$.
\end{hypothesis}

\begin{construction}[Bead-collapse diagrams and mates]
\label{con:mocc-bead-collapse-data}
Assume \lk{hypothesis.7.2.13}{Hypothesis\nobreakspace 7.2.13\null }, with $\operatorname{fgt}$ as in \lk{construction.7.2.9}{Construction\nobreakspace 7.2.9\null }.
\begin{enumerate}[label=\textup{(\arabic*)}]
  \item\ilb{item:mocc-bead-collapse-data-mate}
    Let $\widehat r\colon\widetilde V|_{\cJ_{(\vec d,1)}^{\op}}\Rightarrow(\operatorname{fgt}^{\op})^*(V|_{\cJ_{\vec d}^{\op}})$ in $\Fun(\cJ_{(\vec d,1)}^{\op},\Spa)_{/V_0\times V_0}$ be the unique transformation induced by $r$ (\lk{section*.695}{Lemma\nobreakspace 7.2.10\null \nobreakspace\textup{{\textup  {(ii)}}\null }}), and write
    \[
      \widehat r_!\colon\operatorname{fgt}^{\op}_!\bigl(\widetilde V|_{\cJ_{(\vec d,1)}^{\op}}\bigr)\Longrightarrow V|_{\cJ_{\vec d}^{\op}}
      \qquad\text{in }\Fun\bigl(\cJ_{\vec d}^{\op},\Spa\bigr)_{/V_0\times V_0}
    \]
    for its adjoint mate under $\operatorname{fgt}^{\op}_!\dashv(\operatorname{fgt}^{\op})^*$ (\cite[{Corollary~7.3.6.3, \href{https://kerodon.net/tag/030B}{Tag\nobreakspace 030B}}]{Lur18}).
  \item\ilb{item:mocc-bead-collapse-data-fibres}
    Fix $J=(T,\alpha)\in\cJ_{\vec d}$ with $b$ beads of lengths $m_1,\ldots,m_b$ and degree tuples $\vec\delta^{(1)},\ldots,\vec\delta^{(b)}$, and fix $z=(z_1,\ldots,z_b;w_0,\ldots,w_b)\in V(J)$.
    Write $\mathrm{jt}_s$ ($0\leq s\leq b$), $e_{t,i}$ ($1\leq t\leq b$, $1\leq i\leq m_t$), and $u_{t,j}$ ($1\leq t\leq b$, $0\leq j\leq m_t$) for the objects of $\operatorname{fgt}^{-1}(J)$ (\lk{lemma.7.2.11}{Lemma\nobreakspace 7.2.11\null }).
    Define the fibre space $F_J(z):=\fib_z((\widehat r_!)_J)$ and the fibre diagram
    \[
      D_z:=\fib_z\bigl(\widehat r|_{(\operatorname{fgt}^{-1}(J))^{\op}}\bigr)\colon\bigl(\operatorname{fgt}^{-1}(J)\bigr)^{\op}\longrightarrow\Spa.
    \]
    For each $1\leq t\leq b$, each $1\leq i\leq m_t$, and each $0\leq j\leq m_t$, let $\widetilde\delta^{(t,i)}$ be obtained from $\vec\delta^{(t)}$ by adding $\epsilon$-degree~$1$ to slot~$i$, and let $\widehat\delta^{(t,j)}$ be obtained from $\vec\delta^{(t)}$ by inserting $(0,1)$ at slot $j+1$.
  \item\ilb{item:mocc-bead-collapse-data-quotient}
    Let $\Lambda_b$ be the height-$1$ zigzag poset
    \[
      \Lambda_b=\bigl(\mathrm{jt}_0\longleftarrow\mathrm{bd}_1\longrightarrow\mathrm{jt}_1\longleftarrow\mathrm{bd}_2\longrightarrow\cdots\longleftarrow\mathrm{bd}_b\longrightarrow\mathrm{jt}_b\bigr).
    \]
    Define the poset quotient $q_J\colon(\operatorname{fgt}^{-1}(J))^{\op}\to\Lambda_b$ by fixing $\mathrm{jt}_s$ for each $0\leq s\leq b$ and collapsing $\{u_{t,j}\mid0\leq j\leq m_t\}\cup\{e_{t,i}\mid1\leq i\leq m_t\}$ to $\mathrm{bd}_t$ for each $1\leq t\leq b$, and define the collapsed diagram $\overline D_z:=(q_J)_!D_z\colon\Lambda_b\to\Spa$.
\end{enumerate}
\end{construction}

\begin{lemma}[The mate computes the Segalified row]
\label{lem:mocc-mate-colimit}
Assume \lk{hypothesis.7.2.13}{Hypothesis\nobreakspace 7.2.13\null }, with the adjoint mate $\widehat r_!$ of \lk{construction.7.2.14}{Construction\nobreakspace 7.2.14\null }.
Then the colimit of $\widehat r_!$ over $\cJ_{\vec d}^{\op}$ identifies with
\[
  (\Lseg r)_{1,(\vec d,1)}\colon(\Lseg\widetilde V)_{1,(\vec d,1)}\longrightarrow(\Lseg V)_{1,\vec d}
\]
over $V_0\times V_0$, and for every $(u_-,u_+)\in V_0^2$, the same holds on $(u_-,u_+)$-fibres.
\end{lemma}
\begin{proof}[prf:mocc-mate-colimit]
Because the right adjoints $\nu_{\widetilde E}^{\op}$ and $\nu_{E_{\mathrm{top}}}^{\op}$ (\lk{section*.694}{Lemma\nobreakspace 7.2.10\null \nobreakspace\textup{{\textup  {(i)}}\null }}) are cofinal (\lk{section*.3052}{Proposition\nobreakspace A.1.3\null \nobreakspace\textup{{\textup  {(i)}}\null }}), the necklace formula (\lk{proposition.2.2.4}{Proposition\nobreakspace 2.2.4\null }) and universality of colimits in $\Spa$ (\cite[{Corollary~7.7.3.23, \href{https://kerodon.net/tag/05V5}{Tag\nobreakspace 05V5}}]{Lur18}) identify $\colim_{\cJ_{\vec d}^{\op}}\widehat r_!$ with $(\Lseg r)_{1,(\vec d,1)}$ over $V_0\times V_0$, and hence on each $(u_-,u_+)$-fibre.
\end{proof}

\begin{lemma}[Values of the fibre diagram]
\label{lem:mocc-fibre-values}
Assume \lk{hypothesis.7.2.13}{Hypothesis\nobreakspace 7.2.13\null }, and let $J$, $z$, $F_J(z)$, $D_z$, $\widetilde\delta^{(t,i)}$, and $\widehat\delta^{(t,j)}$ be as in \lk{section*.703}{Construction\nobreakspace 7.2.14\null \nobreakspace\textup{{\textup  {(2)}}\null }}.
Then $F_J(z)\simeq\colim_{(\operatorname{fgt}^{-1}(J))^{\op}}D_z$ and, for the objects of $(\operatorname{fgt}^{-1}(J))^{\op}$, we have the natural equivalences
\begin{equations*}[rL1l]
  D_z(\mathrm{jt}_s) &\simeq \fib_{(s^0)^*(w_s)}\bigl(r\colon\widetilde V_{(0,1)}\longrightarrow V_{(0)}\bigr) & (0\leq s\leq b),\\
  D_z(e_{t,i}) &\simeq \fib_{z_t}\bigl(r\colon\widetilde V_{\widetilde\delta^{(t,i)}}\longrightarrow V_{\vec\delta^{(t)}}\bigr) & (1\leq t\leq b,\ 1\leq i\leq m_t),\\
  D_z(u_{t,j}) &\simeq \fib_{(s^j)^*(z_t)}\bigl(r\colon\widetilde V_{\widehat\delta^{(t,j)}}\longrightarrow V_{(s^j)^*\vec\delta^{(t)}}\bigr) & (1\leq t\leq b,\ 0\leq j\leq m_t).
\end{equations*}
\end{lemma}
\begin{proof}[prf:mocc-fibre-values]
By pointwise left Kan extension (\cite[{Proposition~7.3.5.1, \href{https://kerodon.net/tag/0300}{Tag\nobreakspace 0300}}]{Lur18}, \cite[{Corollary~7.3.6.3, \href{https://kerodon.net/tag/030B}{Tag\nobreakspace 030B}}]{Lur18}) and cofinality of $\iota_J$ (\lk{lemma.7.2.12}{Lemma\nobreakspace 7.2.12\null }), we have $(\operatorname{fgt}^{\op}_!\widetilde V)(J)\simeq\colim_{(\operatorname{fgt}^{-1}(J))^{\op}}\widetilde V$, so universality of colimits in $\Spa$ (\cite[{Corollary~7.7.3.23, \href{https://kerodon.net/tag/05V5}{Tag\nobreakspace 05V5}}]{Lur18}) gives $F_J(z)\simeq\colim_{(\operatorname{fgt}^{-1}(J))^{\op}}D_z$.
On every $\widetilde J\in\operatorname{fgt}^{-1}(J)$, every bead other than the unique $\epsilon$-bead has $\epsilon$-degree~$0$ and therefore maps by an equivalence onto the corresponding bead space of $V(J)$ (and $\widetilde V_0\xrightarrow{\simeq}V_0$) by hypothesis.

For each $0\leq s\leq b$, write $V(J)\simeq A\times_{V_0}B$, where $A$ is the fibre product of the first $s$ beads (or $A=V_0$ for $s=0$) and $B$ is the fibre product of the remaining $b-s$ beads (or $B=V_0$ for $s=b$).
Because $r\colon\widetilde V_{(0,1)}\to V_{(0)}\xleftarrow{\simeq}V_0$ factors $(0^*,1^*)\colon\widetilde V_{(0,1)}\to V_0\times V_0$ through the diagonal $\Delta_{V_0}$, pullback pasting (\cite[{Proposition~7.6.2.40, \href{https://kerodon.net/tag/03FZ}{Tag\nobreakspace 03FZ}}]{Lur18}) gives the equivalences
\[
  \widetilde V(\mathrm{jt}_s)\;\simeq\;(A\times B)\mathop{\times}_{V_0\times V_0}\widetilde V_{(0,1)}
  \;\simeq\;(A\times B)\mathop{\times}_{V_0\times V_0}\bigl(V_0\mathop{\times}_{V_0}\widetilde V_{(0,1)}\bigr)
  \;\simeq\;V(J)\mathop{\times}_{V_0}\widetilde V_{(0,1)},
\]
so $D_z(\mathrm{jt}_s)\simeq\fib_{(s^0)^*(w_s)}(\widetilde V_{(0,1)}\to V_{(0)})$.

Fix $1\leq t\leq b$.
Let $A'$ be the fibre product of beads $1,\ldots,t-1$ (or $V_0$ for $t=1$) and let $B'$ be the fibre product of beads $t+1,\ldots,b$ (or $V_0$ for $t=b$).
Then we have the equivalences
\begin{equations*}[rL1l]
  V(J) &\simeq (A'\times B')\mathop{\times}_{V_0\times V_0}V_{\vec\delta^{(t)}}, & \\
  \widetilde V(e_{t,i}) &\simeq (A'\times B')\mathop{\times}_{V_0\times V_0}\widetilde V_{\widetilde\delta^{(t,i)}} & (1\leq i\leq m_t),\\
  \widetilde V(u_{t,j}) &\simeq (A'\times B')\mathop{\times}_{V_0\times V_0}\widetilde V_{\widehat\delta^{(t,j)}} & (0\leq j\leq m_t).
\end{equations*}
Cancelling $A'\times B'$ by pullback pasting gives, for every $1\leq i\leq m_t$, $D_z(e_{t,i})\simeq\fib_{z_t}(\widetilde V_{\widetilde\delta^{(t,i)}}\to V_{\vec\delta^{(t)}})$, and for every $0\leq j\leq m_t$, $D_z(u_{t,j})\simeq\fib_{(s^j)^*(z_t)}(\widetilde V_{\widehat\delta^{(t,j)}}\to V_{(s^j)^*\vec\delta^{(t)}})$.
\end{proof}

\begin{proposition}[Bead collapse]
\label{prop:mocc-bead-collapse}
Assume \lk{hypothesis.7.2.13}{Hypothesis\nobreakspace 7.2.13\null }, and let $J$, $z$, $F_J(z)$, $D_z$, $q_J$, and $\overline D_z$ be as in \lk{construction.7.2.14}{Construction\nobreakspace 7.2.14\null }.
Suppose that for every $1\leq t\leq b$, every $0\leq j<m_t$, and every $1\leq j'\leq m_t$, both inner-coface morphisms $u_{t,j}\to e_{t,j+1}$ and $u_{t,j'}\to e_{t,j'}$ in $(\operatorname{fgt}^{-1}(J))^{\op}$ induce equivalences on $D_z$.
Then $q_J\colon(\operatorname{fgt}^{-1}(J))^{\op}\to\Lambda_b$ induces an iterated-pushout equivalence
\[
  F_J(z)\;\simeq\;\colim_{\Lambda_b}\overline D_z\;\simeq\;\overline D_z(\mathrm{jt}_0)\mathop{\amalg}_{\overline D_z(\mathrm{bd}_1)}\overline D_z(\mathrm{jt}_1)\mathop{\amalg}_{\overline D_z(\mathrm{bd}_2)}\cdots\mathop{\amalg}_{\overline D_z(\mathrm{bd}_b)}\overline D_z(\mathrm{jt}_b).
\]
Moreover, for every $0\leq s\leq b$, every $1\leq t\leq b$, and every $1\leq i\leq m_t$, we have $\overline D_z(\mathrm{jt}_s)\simeq D_z(\mathrm{jt}_s)$ and $\overline D_z(\mathrm{bd}_t)\simeq D_z(u_{t,0})\simeq D_z(e_{t,i})\simeq D_z(u_{t,m_t})$, identifying $\overline D_z(\mathrm{bd}_t)\to\overline D_z(\mathrm{jt}_{t-1})$ with $D_z(u_{t,0})\to D_z(\mathrm{jt}_{t-1})$ and $\overline D_z(\mathrm{bd}_t)\to\overline D_z(\mathrm{jt}_t)$ with $D_z(u_{t,m_t})\to D_z(\mathrm{jt}_t)$.
\end{proposition}
\begin{proof}[prf:mocc-bead-collapse]
For every $1\leq t\leq b$, set $Z_t:=q_J^{-1}(\mathrm{bd}_t)=(u_{t,0}\to e_{t,1}\leftarrow\cdots\to e_{t,m_t}\leftarrow u_{t,m_t})$.
We show by induction on $m_t\geq1$ that for every $x\in Z_t$, the inclusion $\{x\}\hookrightarrow Z_t$ induces an equivalence $D_z(x)\xrightarrow{\simeq}\colim_{Z_t}D_z$.
In the base case $m_t=1$, $Z_t=(u_{t,0}\to e_{t,1}\leftarrow u_{t,1})$ has terminal object $e_{t,1}$, and both morphisms induce equivalences on $D_z$.
For $m_t\geq2$, writing $Z_t=Z_t'\amalg_{\{u_{t,m_t-1}\}}(u_{t,m_t-1}\to e_{t,m_t}\leftarrow u_{t,m_t})$, \lk{proposition.A.1.7}{Proposition\nobreakspace A.1.7\null } yields the induction step.

We compute the pointwise left Kan extension $\overline D_z=(q_J)_!D_z$ (\cite[{Proposition~7.3.5.1, \href{https://kerodon.net/tag/0300}{Tag\nobreakspace 0300}}]{Lur18}, \cite[{Corollary~7.3.6.3, \href{https://kerodon.net/tag/030B}{Tag\nobreakspace 030B}}]{Lur18}) at each object of $\Lambda_b$:
\begin{enumerate}[label=\textup{(\alph*)}]
  \item For every $1\leq t\leq b$, at $\mathrm{bd}_t$ we have $(q_J)_{/\mathrm{bd}_t}=Z_t$, so for every $x\in Z_t$ we obtain $\overline D_z(\mathrm{bd}_t)\simeq\colim_{Z_t}D_z\xleftarrow{\simeq}D_z(x)$.
  \item At $\mathrm{jt}_0$, we have $(q_J)_{/\mathrm{jt}_0}=(\mathrm{jt}_0\leftarrow u_{1,0})\amalg_{\{u_{1,0}\}}Z_1$, so \lk{proposition.A.1.7}{Proposition\nobreakspace A.1.7\null } gives the equivalences
  \[
    \overline D_z(\mathrm{jt}_0)\;\simeq\;D_z(\mathrm{jt}_0)\mathop{\amalg}_{D_z(u_{1,0})}\colim_{Z_1}D_z\;\xleftarrow{\ \simeq\ }\;D_z(\mathrm{jt}_0).
  \]
  This identifies $\overline D_z(\mathrm{bd}_1)\to\overline D_z(\mathrm{jt}_0)$ with $D_z(u_{1,0})\to D_z(\mathrm{jt}_0)$.
  \item At $\mathrm{jt}_b$, we have $(q_J)_{/\mathrm{jt}_b}=Z_b\amalg_{\{u_{b,m_b}\}}(u_{b,m_b}\to\mathrm{jt}_b)$, so \lk{proposition.A.1.7}{Proposition\nobreakspace A.1.7\null } gives the equivalences
  \[
    \overline D_z(\mathrm{jt}_b)\;\simeq\;\bigl(\colim_{Z_b}D_z\bigr)\mathop{\amalg}_{D_z(u_{b,m_b})}D_z(\mathrm{jt}_b)\;\xleftarrow{\ \simeq\ }\;D_z(\mathrm{jt}_b).
  \]
  This identifies $\overline D_z(\mathrm{bd}_b)\to\overline D_z(\mathrm{jt}_b)$ with $D_z(u_{b,m_b})\to D_z(\mathrm{jt}_b)$.
  \item For every $1\leq s\leq b-1$, at $\mathrm{jt}_s$ we have
  \[
    (q_J)_{/\mathrm{jt}_s}=Z_s\mathop{\amalg}_{\{u_{s,m_s}\}}(u_{s,m_s}\to\mathrm{jt}_s\leftarrow u_{s+1,0})\mathop{\amalg}_{\{u_{s+1,0}\}}Z_{s+1}.
  \]
  Applying \lk{proposition.A.1.7}{Proposition\nobreakspace A.1.7\null } cancels both $Z_s$ and $Z_{s+1}$.
  This yields the equivalence $D_z(\mathrm{jt}_s)\xrightarrow{\simeq}\overline D_z(\mathrm{jt}_s)$ and identifies the two incoming arrows with $D_z(u_{s,m_s})\to D_z(\mathrm{jt}_s)$ and $D_z(u_{s+1,0})\to D_z(\mathrm{jt}_s)$.
\end{enumerate}
Hence \lk{lemma.7.2.16}{Lemma\nobreakspace 7.2.16\null } gives $F_J(z)\simeq\colim_{(\operatorname{fgt}^{-1}(J))^{\op}}D_z\simeq\colim_{\Lambda_b}\overline D_z$, which expands into the displayed iterated pushout by induction on $b\geq1$ along $\Lambda_b=\Lambda_{b-1}\amalg_{\{\mathrm{jt}_{b-1}\}}(\mathrm{jt}_{b-1}\leftarrow\mathrm{bd}_b\to\mathrm{jt}_b)$ (\lk{proposition.A.1.7}{Proposition\nobreakspace A.1.7\null }).
\end{proof}

\lk{lemma.7.2.21}{Lemma\nobreakspace 7.2.21\null }--\lk{proposition.7.2.23}{Proposition\nobreakspace 7.2.23\null } verify the hypotheses of the bead-collapse formula for the partial last rows of an attachment of $n$-endomorphisms (\lk{construction.7.2.19}{Construction\nobreakspace 7.2.19\null }).

\begin{hypothesis}[Endomorphism-attachment data]
\label{hyp:mocc-endomorphism-attachment}
Let $n\geq2$, set $d:=n-1$, let $K\in\Cpd_n$ have finite discrete top generators $E_{\mathrm{top}}:=\Gen_n(K)$, and put $B:=\Free(K_{\leq d})$ and $C:=\Free(K)$.
Let $E\in\Spa$ and let $\varphi\colon E\to\Map(c_d,B)$ be a map of spaces.
\end{hypothesis}

\begin{construction}[Family of $n$-endomorphism attachments and expanded rows]
\label{con:mocc-endomorphism-attachment}
Assume \lk{hypothesis.7.2.18}{Hypothesis\nobreakspace 7.2.18\null }.
\begin{enumerate}[label=\textup{(\arabic*)}]
  \item\ilb{item:mocc-endomorphism-attachment-category}
    Let $\widetilde K\in\Cpd_n$ be obtained from $K$ by adjoining the $E$-indexed family of $n$-generators $(\omega_e)_{e\in E}$ along $(\varphi,\varphi)\colon E\to\Map(\partial c_n,B)$, and write $\widetilde C:=\Free(\widetilde K)=C[(\omega_e)_{e\in E}]$ for the resulting attachment of $n$-endomorphisms $\omega_e\colon\varphi(e)\Rightarrow\varphi(e)$ to $C$ (\lk{definition.2.1.2}{Definition\nobreakspace 2.1.2\null }).
    Let $h\colon E\times c_n\to B$ be the map adjoint to $\walkingid^*\varphi$, which restricts to $(\varphi,\varphi)$ on $E\times\partial c_n$ (\lk{notation.1.1.10}{Notation\nobreakspace 1.1.10\null }).
    Let $r_\omega\colon\widetilde C\to C$ be the retraction induced by $\id_C$ and $E\times c_n\xrightarrow{h}B\to C$, which sends $\omega_e\mapsto\walkingid^*\varphi(e)$.
  \item\ilb{item:mocc-endomorphism-attachment-rows}
    Write $\operatorname{Exp}_\bullet$ and $\widetilde{\operatorname{Exp}}_\bullet$ for the expanded simplicial $d$-categories of $C$ and $\widetilde C$ (\lk{section*.179}{Theorem\nobreakspace 2.4.13\null \nobreakspace\textup{{\textup  {(b)}}\null }}).
    Evaluating at $c_d$ gives the rows $V$ and $\widetilde V$.
    Put $\widetilde E:=E_{\mathrm{top}}\amalg\{\epsilon\}$, and let $\pi\colon G_{\N^{\widetilde E}}\to G_{\N^{E_{\mathrm{top}}}}$ forget the $\epsilon$-coordinate, also when $E_{\mathrm{top}}=\varnothing$.
    Grade $V$ and $\widetilde V$ by $G_{\N^{E_{\mathrm{top}}}}$ and $G_{\N^{\widetilde E}}$ using the weights that record each old generator separately and give each $\omega_e$ weight $1$ in the $\epsilon$-coordinate.

    Let $\chi\colon E_{\mathrm{top}}\to\Map(\partial c_n,B)$ be the attaching map of $K$, and let $\widetilde\chi:=(\chi,(\varphi,\varphi))$ be that of $\widetilde K$.
    On the pointwise nerves of these attachments (\lk{notation.2.3.3}{Notation\nobreakspace 2.3.3\null }), let
    \[
      R\colon N_n^{\mathrm{pw}}(B,\widetilde\chi)
      \simeq N_n^{\mathrm{pw}}(B,\chi)\mathop{\amalg}_{E\times N_n\partial c_n}(E\times N_nc_n)
      \longrightarrow N_n^{\mathrm{pw}}(B,\chi)
    \]
    be the retraction induced by the identity and $N_nh\colon E\times N_nc_n\to N_nB$.
    Let $r_\bullet\colon\widetilde{\operatorname{Exp}}_\bullet\to\operatorname{Exp}_\bullet$ be the simplicial retraction that corresponds to $\Lseg_d\cdots\Lseg_1R$ under \lk{lemma.2.4.12}{Lemma\nobreakspace 2.4.12\null }, and let $r_{\mathrm{row}}\colon\widetilde V\to V$ be its value at $c_d$.
  \item\ilb{item:mocc-endomorphism-attachment-expanded}
    For every $m\geq0$, set $\operatorname{Exp}_m^{\mathrm{one}}:=\operatorname{Exp}_m[(\varphi(e)^+)_{e\in E}]$ with retraction $r_m^{\mathrm{one}}\colon\operatorname{Exp}_m^{\mathrm{one}}\to\operatorname{Exp}_m$ fixing $\operatorname{Exp}_m$ and sending each $\varphi(e)^+$ to $\varphi(e)$.
    For every $m\geq1$ and every $1\leq i\leq m$, let $\operatorname{sl}_i\colon\operatorname{Exp}_m^{\mathrm{one}}\inertto\widetilde{\operatorname{Exp}}_m$ be the realization of the computad map fixing $K^{(m)}$ and sending each $\varphi(e)^+$ to $\bar\omega_{e,i}$.
  \item\ilb{item:mocc-endomorphism-attachment-label}
    Projecting the grading of $\widetilde C$ to $\Bdeloop{n}\mathbb F(E)$ and restricting evaluation at $c_n$ to total $\epsilon$-degree~$1$ gives the \emph{label map} (\lk{section*.178}{Theorem\nobreakspace 2.4.13\null \nobreakspace\textup{{\textup  {(a)}}\null }})
    \[
      \operatorname{lab}_{\mathrm{tot}}\colon\Map(c_n,\widetilde C)_{\deg_\epsilon=1}\longrightarrow\mathbb F(E)_{\deg=1}\simeq E.
    \]
    When $E_{\mathrm{top}}\neq\varnothing$ and $\vec d\in\N^{E_{\mathrm{top}}}\setminus\{0\}$, the corresponding projection of the row grading gives $\widetilde V\to\mathrm{N}(\Bdeloop{1}\mathbb F(E))$ over $G_{\N}$ (\lk{section*.179}{Theorem\nobreakspace 2.4.13\null \nobreakspace\textup{{\textup  {(b)}}\null }}).
    For every $\widetilde J=(T,\widetilde\alpha)\in\cJ_{(\vec d,1)}$, the total $\epsilon$-degree of $\widetilde J$ is~$1$, so composing $\widetilde V(\widetilde J)\to\mathrm{N}(\Bdeloop{1}\mathbb F(E))(T)$ with edge multiplication lands in $\mathbb F(E)_{\deg=1}\simeq E$.
    Write $\operatorname{lab}\colon\widetilde V|_{\cJ_{(\vec d,1)}^{\op}}\Rightarrow\const(E)$ for the resulting natural transformation and $\operatorname{lab}_!\colon\operatorname{fgt}^{\op}_!(\widetilde V|_{\cJ_{(\vec d,1)}^{\op}})\Rightarrow\const(E)$ for its adjoint mate.
\end{enumerate}
\end{construction}

\begin{lemma}[Rows compute the retraction of an endomorphism attachment]
\label{lem:mocc-row-retraction}
Assume \lk{hypothesis.7.2.18}{Hypothesis\nobreakspace 7.2.18\null }, and use the retractions $r_\omega$, $r_\bullet$, and $r_{\mathrm{row}}$ of \lk{construction.7.2.19}{Construction\nobreakspace 7.2.19\null }.
\begin{enumerate}[label=\textup{(\roman*)}]
  \item\ilb{item:mocc-row-retraction-values}
    For every $m\geq0$, the functor $r_m\colon\widetilde{\operatorname{Exp}}_m\to\operatorname{Exp}_m$ fixes $\operatorname{Exp}_m$ and sends $\bar\omega_{e,i}$ to $\mathrm{in}_m\varphi(e)$ for every $e\in E$ and every $1\leq i\leq m$.
    The map $r_{\mathrm{row}}$ lies over $\pi\colon G_{\N^{\widetilde E}}\to G_{\N^{E_{\mathrm{top}}}}$.
  \item\ilb{item:mocc-row-retraction-cells}
    Under the equivalences $(\Lseg\widetilde V)_1\simeq\Map(c_n,\widetilde C)$ and $(\Lseg V)_1\simeq\Map(c_n,C)$ of \lk{section*.180}{Theorem\nobreakspace 2.4.13\null \nobreakspace\textup{{\textup  {(c)}}\null }}, the map $(\Lseg r_{\mathrm{row}})_1$ is $(r_\omega)_*$ over $\N^{E_{\mathrm{top}}}\times\Map(c_d,B)^2$.
\end{enumerate}
\end{lemma}
\begin{proof}[prf:mocc-row-retraction]
\emph{Assertion~\lk{section*.712}{\textup{{\textup  {(i)}}\null }}.}
By \lk{lemma.2.3.18}{Lemma\nobreakspace 2.3.18\null }, the slice of $N_nc_n$ at last index $m$ is obtained from that of $N_n\partial c_n$ by attaching $m$ copies of $N_dc_d$, and the vertex $0\in[m]$ sends each copy to the source hemisphere.
The nerve $N_nc_d$ is constant in the last direction (\lk{section*.54}{Proposition\nobreakspace 1.1.24\null \nobreakspace\textup{{\textup  {(i)}}\null }}), so $N_n\walkingid\colon N_nc_n\to N_nc_d$ may be computed on each copy at this vertex.
There it is the identity of $N_dc_d$, because $\walkingid\circ\sigma_d^-=\id_{c_d}$ (\lk{notation.1.1.10}{Notation\nobreakspace 1.1.10\null }).
Hence the slice of $R$ is the identity on the slice of $N_n^{\mathrm{pw}}(B,\chi)$, and on each of the $m$ new copies of $E\times N_dc_d$ it is the nerve of the map $E\times c_d\to B$ adjoint to $\varphi$.
The equivalences of \lk{lemma.2.4.12}{Lemma\nobreakspace 2.4.12\null } are induced by the legs of these pushouts, so $r_m$ has the stated values.

In the grading of $N_n^{\mathrm{pw}}(B,\chi)$ by $\N^{E_{\mathrm{top}}}$, the subspace $N_nB$ has degree~$0$, and the new cells have degree~$0$ in $\N^{E_{\mathrm{top}}}$ (\lk{construction.2.3.20}{Construction\nobreakspace 2.3.20\null }).
Thus $R$ preserves these degrees, and so does $\Lseg_d\cdots\Lseg_1R$ (\lk{lemma.2.3.21}{Lemma\nobreakspace 2.3.21\null }).

\emph{Assertion~\lk{section*.713}{\textup{{\textup  {(ii)}}\null }}.}
The square
\[
  \dg{87}{133.42383pt}{27.57347pt}{29.5735pt}
\]
commutes, because both composites are induced by the comparison map on $N_n^{\mathrm{pw}}(B,\chi)$ and by the nerve of $E\times c_n\xrightarrow{h}B\to C$ on the new cells.
By \lk{theorem.2.3.22}{Theorem\nobreakspace 2.3.22\null }, the vertical maps exhibit $N_n\widetilde C$ and $N_nC$ as $\Lseg_n\cdots\Lseg_1$ of their sources, so $\Lseg_n\cdots\Lseg_1R$ is $N_nr_\omega$.
Since $\Lseg_n$ acts pointwise in the first $d$ directions, evaluating at $(1,\ldots,1)$ identifies $(\Lseg r_{\mathrm{row}})_1$ with $(r_\omega)_*$.
This identification respects the degrees by~\lk{section*.712}{\textup{{\textup  {(i)}}\null }} and the two faces because $R$ fixes $N_nB$.
\end{proof}

\begin{lemma}[Expanded rows satisfy the bead-collapse hypotheses]
\label{lem:mocc-attachment-row-hypotheses}
Assume \lk{hypothesis.7.2.18}{Hypothesis\nobreakspace 7.2.18\null }, with the graded partial last rows $V,\widetilde V$, retraction $r_{\mathrm{row}}\colon\widetilde V\to V$, and label map $\operatorname{lab}_{\mathrm{tot}}$ of \lk{construction.7.2.19}{Construction\nobreakspace 7.2.19\null }.
Both $V$ and $\widetilde V$ are degeneracy-invariant (\lk{definition.2.4.8}{Definition\nobreakspace 2.4.8\null }), $r_{\mathrm{row}}$ restricts to an equivalence $\widetilde V_{\deg_\epsilon=0}\xrightarrow{\simeq}V$ in $\Fun(\Delta^{\op},\Spa)$, and $\operatorname{lab}_{\mathrm{tot}}$ agrees with the projection to $E$ in \lk{lemma.7.2.7}{Lemma\nobreakspace 7.2.7\null }.
\end{lemma}
\begin{proof}[prf:mocc-attachment-row-hypotheses]
The gradings arise from positive weights on $E_{\mathrm{top}}$ and $E_{\mathrm{top}}\amalg E$, so both rows are degeneracy-invariant (\lk{section*.179}{Theorem\nobreakspace 2.4.13\null \nobreakspace\textup{{\textup  {(b)}}\null }}).
At each level, degree $\epsilon=0$ is the pullback along the inclusion of the labels $E_{\mathrm{top}}\hookrightarrow E_{\mathrm{top}}\amalg E$, since a word has degree $\epsilon=0$ exactly when every letter is an old label.
Cartesian label change for expanded rows identifies this pullback with $V$ (\lk{section*.179}{Theorem\nobreakspace 2.4.13\null \nobreakspace\textup{{\textup  {(b)}}\null }}), and on it $r_{\mathrm{row}}$ is the inverse to the inclusion (\lk{section*.712}{Lemma\nobreakspace 7.2.20\null \nobreakspace\textup{{\textup  {(i)}}\null }}).
The degree-one projection in \lk{lemma.7.2.7}{Lemma\nobreakspace 7.2.7\null } is the projection obtained by evaluating the canonical grading at $c_n$ (\lk{section*.178}{Theorem\nobreakspace 2.4.13\null \nobreakspace\textup{{\textup  {(a)}}\null }}).
This is also the definition of $\operatorname{lab}_{\mathrm{tot}}$.
\end{proof}

\begin{lemma}[Slot inclusions identify fibres with one-hole lifts]
\label{lem:mocc-slot-fibres}
Assume \lk{hypothesis.7.2.18}{Hypothesis\nobreakspace 7.2.18\null } with $E_{\mathrm{top}}\neq\varnothing$ and $\vec d\in\N^{E_{\mathrm{top}}}\setminus\{0\}$, and form the data of \lk{construction.7.2.19}{Construction\nobreakspace 7.2.19\null } and \lk{construction.7.2.14}{Construction\nobreakspace 7.2.14\null } for $r_{\mathrm{row}}$ (\lk{lemma.7.2.21}{Lemma\nobreakspace 7.2.21\null }).
For every $m\geq1$, every $1\leq i\leq m$, and every $E_{\mathrm{top}}$-slot degree vector $\vec\delta\in(\N^{E_{\mathrm{top}}})^m$, let $V_{\vec\delta}\subseteq V_m=\Map(c_d,\operatorname{Exp}_m)$ be the summand of slot degrees $\vec\delta$, let $\Map(c_d,\operatorname{Exp}_m^{\mathrm{one}})_{\vec\delta,\deg_{\mathrm{new}}=1}$ be its preimage in $\Map(c_d,\operatorname{Exp}_m^{\mathrm{one}})_{\deg_{\mathrm{new}}=1}$ under $r_m^{\mathrm{one}}$, and let $\vec\delta_{+i}$ be obtained from $\vec\delta$ by adding $\epsilon$-degree~$1$ in slot~$i$.
Then $r_m\circ\operatorname{sl}_i\simeq r_m^{\mathrm{one}}$, and $(\operatorname{sl}_i)_*$ induces an equivalence
\[
  (\operatorname{sl}_i)_*\colon\Map\bigl(c_d,\operatorname{Exp}_m^{\mathrm{one}}\bigr)_{\vec\delta,\deg_{\mathrm{new}}=1}\xrightarrow{\ \simeq\ }\widetilde V_{\vec\delta_{+i}}
  \qquad\text{in }\Spa_{/V_{\vec\delta}\times E}.
\]
In particular, for $J$ and $z$ as in \lk{section*.703}{Construction\nobreakspace 7.2.14\null \nobreakspace\textup{{\textup  {(2)}}\null }}, the single-slot inclusions $(\operatorname{sl}_i)_*$, $(\operatorname{sl}_{j+1})_*$, and $(\operatorname{sl}_1)_*$ induce equivalences in $\Spa_{/E}$,
\begin{equations*}[rL1l]
  D_z(e_{t,i}) &\simeq \int_{e\in E}\Lift_d\bigl(\operatorname{Exp}_{m_t};\varphi(e),z_t\bigr) & (1\leq t\leq b,\ 1\leq i\leq m_t),\\
  D_z(u_{t,j}) &\simeq \int_{e\in E}\Lift_d\bigl(\operatorname{Exp}_{m_t+1};\varphi(e),(s^j)^*(z_t)\bigr) & (1\leq t\leq b,\ 0\leq j\leq m_t),\\
  D_z(\mathrm{jt}_s) &\simeq \int_{e\in E}\Lift_d\bigl(\operatorname{Exp}_1;\varphi(e),(s^0)^*(w_s)\bigr) & \\
    &\simeq \int_{e\in E}\Lift_d\bigl(B;\varphi(e),w_s\bigr) & (0\leq s\leq b).
\end{equations*}
\end{lemma}
\begin{proof}[prf:mocc-slot-fibres]
Let $m\geq1$, let $1\leq i\leq m$, and let $\vec\delta\in(\N^{E_{\mathrm{top}}})^m$.
Splitting the auxiliary $d$-generators of $\widetilde{\operatorname{Exp}}_m$ into $(E_{\mathrm{top}}\times\{1,\ldots,m\})\amalg(E\times\{i\})$ and the dropped slots $E\times(\{1,\ldots,m\}\setminus\{i\})$ presents $\widetilde{\operatorname{Exp}}_m$ as a free attachment over $\operatorname{Exp}_m^{\mathrm{one}}$ via $\operatorname{sl}_i\colon\operatorname{Exp}_m^{\mathrm{one}}\inertto\widetilde{\operatorname{Exp}}_m$.
Because $r_m\colon\widetilde{\operatorname{Exp}}_m\to\operatorname{Exp}_m$ fixes $\operatorname{Exp}_m$ and sends each $\bar\omega_{e,i}$ to $\mathrm{in}_m\varphi(e)$ (\lk{section*.712}{Lemma\nobreakspace 7.2.20\null \nobreakspace\textup{{\textup  {(i)}}\null }}), we have $r_m\circ\operatorname{sl}_i\simeq r_m^{\mathrm{one}}$.
On cells of degree $\vec\delta_{+i}$, the total multiplicity of the dropped generators is the sum of the $\epsilon$-degrees outside slot~$i$, which is~$0$.
Hence \lk{lemma.2.3.21}{Lemma\nobreakspace 2.3.21\null } and \lk{theorem.2.3.22}{Theorem\nobreakspace 2.3.22\null } yield an equivalence $(\operatorname{sl}_i)_*\colon\Map(c_d,\operatorname{Exp}_m^{\mathrm{one}})_{\vec\delta,\deg_{\mathrm{new}}=1}\xrightarrow{\simeq}\widetilde V_{\vec\delta_{+i}}$ in $\Spa_{/V_{\vec\delta}\times E}$.
Because $r_m^{\mathrm{one}}$ fixes the $E_{\mathrm{top}}$-generators and sends each $\varphi(e)^+$ into $B$, which has $E_{\mathrm{top}}$-degree~$0$, it preserves $E_{\mathrm{top}}$-slot degrees (\lk{lemma.2.4.16}{Lemma\nobreakspace 2.4.16\null }).
Hence, for every $y\in V_{\vec\delta}$, \lk{lemma.7.2.7}{Lemma\nobreakspace 7.2.7\null } in dimension~$d$ yields the equivalences in $\Spa_{/E}$,
\begin{equations*}[rL]
  \fib_y\bigl(r_{\mathrm{row}}\colon\widetilde V_{\vec\delta_{+i}}\to V_{\vec\delta}\bigr)
  &\simeq\fib_y\bigl(r_m^{\mathrm{one}}\colon\Map(c_d,\operatorname{Exp}_m^{\mathrm{one}})_{\deg_{\mathrm{new}}=1}\to\Map(c_d,\operatorname{Exp}_m)\bigr)\\
  &\simeq\int_{e\in E}\Lift_d\bigl(\operatorname{Exp}_m;\varphi(e),y\bigr).
\end{equations*}
The three degree vectors of \lk{lemma.7.2.16}{Lemma\nobreakspace 7.2.16\null } have this form: $\widetilde\delta^{(t,i)}=(\vec\delta^{(t)})_{+i}$ at level $m_t$, $\widehat\delta^{(t,j)}=((s^j)^*\vec\delta^{(t)})_{+(j+1)}$ at level $m_t+1$, and $(0,1)=(0)_{+1}$ at level~$1$.
Inserting the base points $z_t$, $(s^j)^*(z_t)$, and $(s^0)^*(w_s)$ gives the displayed equivalences for $D_z(e_{t,i})$, $D_z(u_{t,j})$, and the first equivalence for $D_z(\mathrm{jt}_s)$.

It remains to prove the second equivalence for $D_z(\mathrm{jt}_s)$.
Let $0\leq s\leq b$ and $e\in E$.
Every lift in $\Lift_d(\operatorname{Exp}_1;\varphi(e),(s^0)^*(w_s))$ retracts to a cell of $E_{\mathrm{top}}$-degree~$0$, hence has $E_{\mathrm{top}}$-degree~$0$ (\lk{lemma.2.4.16}{Lemma\nobreakspace 2.4.16\null }).
By \lk{lemma.2.3.21}{Lemma\nobreakspace 2.3.21\null } and \lk{theorem.2.3.22}{Theorem\nobreakspace 2.3.22\null }, the zero fibre of $E_{\mathrm{top}}$-degree of $\operatorname{Exp}_1[\varphi(e)^+]$ is $B[\varphi(e)^+]$; hence
\[
  \Lift_d\bigl(\operatorname{Exp}_1;\varphi(e),(s^0)^*(w_s)\bigr)\;\simeq\;\Lift_d\bigl(B;\varphi(e),w_s\bigr),
\]
and taking dependent sums over $e\in E$ yields the second equivalence for $D_z(\mathrm{jt}_s)$.
\end{proof}

\begin{proposition}[Bead collapse for endomorphism attachments]
\label{prop:mocc-attachment-row-bead-collapse}
Assume \lk{hypothesis.7.2.18}{Hypothesis\nobreakspace 7.2.18\null } with $E_{\mathrm{top}}\neq\varnothing$ and $\vec d\in\N^{E_{\mathrm{top}}}\setminus\{0\}$, and form the data of \lk{construction.7.2.19}{Construction\nobreakspace 7.2.19\null } and \lk{construction.7.2.14}{Construction\nobreakspace 7.2.14\null } for $r_{\mathrm{row}}$ (\lk{lemma.7.2.21}{Lemma\nobreakspace 7.2.21\null }).
Let $J$ and $z$ be as in \lk{section*.703}{Construction\nobreakspace 7.2.14\null \nobreakspace\textup{{\textup  {(2)}}\null }}.
For each $1\leq t\leq b$, let $V_{\vec\delta^{(t)}}\subseteq V_{m_t}=\Map(c_d,\operatorname{Exp}_{m_t})$ be the summand of slot degrees $\vec\delta^{(t)}$, let $\Map(c_d,\operatorname{Exp}_{m_t}^{\mathrm{one}})_{\vec\delta^{(t)},\deg_{\mathrm{new}}=1}$ be its preimage in $\Map(c_d,\operatorname{Exp}_{m_t}^{\mathrm{one}})_{\deg_{\mathrm{new}}=1}$ under $r_{m_t}^{\mathrm{one}}$, and let $\ev_0^+,\ev_{m_t}^+\colon\operatorname{Exp}_{m_t}^{\mathrm{one}}\to B[(\varphi(e)^+)_{e\in E}]$ extend $\ev_0,\ev_{m_t}$ by fixing every $\varphi(e)^+$.
Then under the colimit identification $(\Lseg\widetilde V)_{1,(\vec d,1)}\simeq\colim_{\cJ_{\vec d}^{\op}}\operatorname{fgt}^{\op}_!(\widetilde V|_{\cJ_{(\vec d,1)}^{\op}})$ of \lk{lemma.7.2.15}{Lemma\nobreakspace 7.2.15\null }, the colimit $\colim\operatorname{lab}_!\colon(\Lseg\widetilde V)_{1,(\vec d,1)}\to E$ agrees with the restriction $\operatorname{lab}_{\mathrm{tot}}|_{(\Lseg\widetilde V)_{1,(\vec d,1)}}$ (\lk{section*.711}{Construction\nobreakspace 7.2.19\null \nobreakspace\textup{{\textup  {(4)}}\null }}), $F_J(z)$ and $D_z$ lift along $\operatorname{lab}$ to $\Spa_{/E}$, every inner-coface morphism in $(\operatorname{fgt}^{-1}(J))^{\op}$ induces an equivalence on $D_z$, and \lk{proposition.7.2.17}{Proposition\nobreakspace 7.2.17\null } yields $F_J(z)\simeq\colim_{\Lambda_b}\overline D_z$ in $\Spa_{/E}$.
Moreover, for every $0\leq s\leq b$ and every $1\leq t\leq b$, we have the equivalences in $\Spa_{/E}$,
\begin{equations*}[rL]
  \overline D_z(\mathrm{jt}_s) &\simeq \fib_{w_s}\Bigl(\Map\bigl(c_d,B[(\varphi(e)^+)_{e\in E}]\bigr)_{\deg_{\mathrm{new}}=1}\to\Map(c_d,B)\Bigr)\\
    &\simeq \int_{e\in E}\Lift_d\bigl(B;\varphi(e),w_s\bigr),\\
  \overline D_z(\mathrm{bd}_t) &\simeq \fib_{z_t}\Bigl(\Map\bigl(c_d,\operatorname{Exp}_{m_t}^{\mathrm{one}}\bigr)_{\vec\delta^{(t)},\deg_{\mathrm{new}}=1}\to V_{\vec\delta^{(t)}}\Bigr)\\
    &\simeq \int_{e\in E}\Lift_d\bigl(\operatorname{Exp}_{m_t};\varphi(e),z_t\bigr),
\end{equations*}
under which $\overline D_z(\mathrm{bd}_t)\to\overline D_z(\mathrm{jt}_{t-1})$ and $\overline D_z(\mathrm{bd}_t)\to\overline D_z(\mathrm{jt}_t)$ are induced by $\ev_0^+$ and $\ev_{m_t}^+$.
\end{proposition}
\begin{proof}[prf:mocc-attachment-row-bead-collapse]
The graded-necklace colimit of \lk{section*.180}{Theorem\nobreakspace 2.4.13\null \nobreakspace\textup{{\textup  {(c)}}\null }} identifies the row grading on the colimit with the grading of $\widetilde C$ evaluated at $c_n$.
Project to $\mathbb F(E)_{\deg=1}\simeq E$ and use \lk{lemma.7.2.15}{Lemma\nobreakspace 7.2.15\null } to identify $\colim_{\cJ_{\vec d}^{\op}}\operatorname{lab}_!$ with $\operatorname{lab}_{\mathrm{tot}}|_{(\Lseg\widetilde V)_{1,(\vec d,1)}}$.
In particular, $\operatorname{lab}$ and $\operatorname{lab}_!$ lift $D_z$ and $F_J(z)$ to $\Spa_{/E}$.
Fix a bead $1\leq t\leq b$ of length $m:=m_t$.
For each $0\leq j\leq m$, split the auxiliary $d$-generators of $\widetilde{\operatorname{Exp}}_{m+1}$ into $(E_{\mathrm{top}}\times(\{1,\ldots,m+1\}\setminus\{j+1\}))\amalg(E\times\{j+1\})$ and the remaining dropped generators.
On cells of degree $\widehat\delta^{(t,j)}$, the total multiplicity of the dropped generators is the sum of the $E_{\mathrm{top}}$-degrees in slot $j+1$ and the $\epsilon$-degrees in the other slots, which is~$0$.
The splitting presents $\widetilde{\operatorname{Exp}}_{m+1}$ as a free attachment over $\operatorname{Exp}_m^{\mathrm{one}}$ via the inclusion $\operatorname{sl}'_j\colon\operatorname{Exp}_m^{\mathrm{one}}\inertto\widetilde{\operatorname{Exp}}_{m+1}$ sending $E_{\mathrm{top}}$-slots $1,\ldots,j$ to $1,\ldots,j$, $E_{\mathrm{top}}$-slots $j+1,\ldots,m$ to $j+2,\ldots,m+1$, and $\varphi(e)^+$ to $\bar\omega_{e,j+1}$.
Since $(s^j)^*\colon\operatorname{Exp}_m\to\operatorname{Exp}_{m+1}$ fixes $B$ and acts in the same way on $E_{\mathrm{top}}$-slots (\lk{construction.6.2.5}{Construction\nobreakspace 6.2.5\null }), while $r_{m+1}(\bar\omega_{e,j+1})\simeq\mathrm{in}_{m+1}\varphi(e)$ (\lk{section*.712}{Lemma\nobreakspace 7.2.20\null \nobreakspace\textup{{\textup  {(i)}}\null }}), we obtain $r_{m+1}\circ\operatorname{sl}'_j\simeq(s^j)^*\circ r_m^{\mathrm{one}}$.
By \lk{lemma.2.3.21}{Lemma\nobreakspace 2.3.21\null }, \lk{theorem.2.3.22}{Theorem\nobreakspace 2.3.22\null }, and $(s^j)^*\colon V_{\vec\delta^{(t)}}\xrightarrow{\simeq}V_{(s^j)^*\vec\delta^{(t)}}$ (\lk{lemma.7.2.21}{Lemma\nobreakspace 7.2.21\null }), $\operatorname{sl}'_j$ induces an equivalence in $\Spa_{/V_{\vec\delta^{(t)}}\times E}$,
\[
  (\operatorname{sl}'_j)_*\colon\Map\bigl(c_d,\operatorname{Exp}_m^{\mathrm{one}}\bigr)_{\vec\delta^{(t)},\deg_{\mathrm{new}}=1}\xrightarrow{\ \simeq\ }\widetilde V_{\widehat\delta^{(t,j)}}.
\]

For $0\leq j\leq m$ and $a\in\{j,j+1\}\cap\{1,\ldots,m\}$, consider the inner coface $d^a\colon[m]\hookrightarrow[m+1]$ inducing $u_{t,j}\to e_{t,a}$ in $(\operatorname{fgt}^{-1}(J))^{\op}$.
Since $d^a(0)=0$ and $d^a(m)=m+1$, \lk{construction.6.2.5}{Construction\nobreakspace 6.2.5\null } shows that $(d^a)^*\colon\widetilde{\operatorname{Exp}}_{m+1}\to\widetilde{\operatorname{Exp}}_m$ maps both slot~$a$ and slot $a+1$ to slot~$a$, fixes slots below~$a$, and shifts slots above $a+1$ down by~$1$.
When $0\leq j<m$ and $a=j+1$, $\operatorname{sl}'_j$ sends $\varphi(e)^+$ to slot~$a$ and the $a$-th $E_{\mathrm{top}}$-slot to slot $a+1$; when $1\leq j\leq m$ and $a=j$, $\operatorname{sl}'_j$ sends the $a$-th $E_{\mathrm{top}}$-slot to slot~$a$ and $\varphi(e)^+$ to slot $a+1$.
In both cases $(d^a)^*\circ\operatorname{sl}'_j\simeq\operatorname{sl}_a$.
Since both $(\operatorname{sl}'_j)_*$ and $(\operatorname{sl}_a)_*$ (\lk{lemma.7.2.22}{Lemma\nobreakspace 7.2.22\null }) are equivalences in $\Spa_{/V_{\vec\delta^{(t)}}\times E}$, the map $(d^a)^*\colon\widetilde V_{\widehat\delta^{(t,j)}}\xrightarrow{\simeq}\widetilde V_{\widetilde\delta^{(t,a)}}$ is an equivalence in $\Spa_{/V_{\vec\delta^{(t)}}\times E}$ and hence induces an equivalence $D_z(u_{t,j})\xrightarrow{\simeq}D_z(e_{t,a})$ in $\Spa_{/E}$ on fibres over $z_t$.

Applying \lk{proposition.7.2.17}{Proposition\nobreakspace 7.2.17\null } yields $F_J(z)\simeq\colim_{\Lambda_b}\overline D_z$ in $\Spa_{/E}$, where for every $1\leq i\leq m_t$ we have $\overline D_z(\mathrm{bd}_t)\simeq D_z(e_{t,i})$ and for every $0\leq s\leq b$ we have $\overline D_z(\mathrm{jt}_s)\simeq D_z(\mathrm{jt}_s)$, as identified by \lk{lemma.7.2.22}{Lemma\nobreakspace 7.2.22\null }.
For the joints, this identification is induced by the inclusion $\iota^+\colon B[(\varphi(e)^+)_{e\in E}]\to\widetilde{\operatorname{Exp}}_1$ with $\varphi(e)^+\mapsto\bar\omega_{e,1}$.

It remains to compute the two transition arrows.
The bead-merge arrow $u_{t,0}\to\mathrm{jt}_{t-1}$ acts on the $\epsilon$-bead by $\tau_0\colon[1]\to[m+1]$ with $\tau_0(0)=0$ and $\tau_0(1)=1$.
By \lk{construction.6.2.5}{Construction\nobreakspace 6.2.5\null }, $\tau_0^*\colon\widetilde{\operatorname{Exp}}_{m+1}\to\widetilde{\operatorname{Exp}}_1$ fixes $B$; for every $e\in E$, it sends $\bar\omega_{e,1}\mapsto\bar\omega_{e,1}$, and for every $\alpha\in E_{\mathrm{top}}$ and every $2\leq i\leq m+1$, it sends $\bar\alpha_i\mapsto\mathrm{src}(\alpha)$.
Hence $\tau_0^*\circ\operatorname{sl}'_0\simeq\iota^+\circ\ev_0^+$, and the arrow is induced by $\ev_0^+$.
For the right endpoint, $u_{t,m}\to\mathrm{jt}_t$ acts on the $\epsilon$-bead by $\tau_m\colon[1]\to[m+1]$ with $\tau_m(0)=m$ and $\tau_m(1)=m+1$.
By \lk{construction.6.2.5}{Construction\nobreakspace 6.2.5\null }, $\tau_m^*\colon\widetilde{\operatorname{Exp}}_{m+1}\to\widetilde{\operatorname{Exp}}_1$ fixes $B$; for every $e\in E$, it sends $\bar\omega_{e,m+1}\mapsto\bar\omega_{e,1}$, and for every $\alpha\in E_{\mathrm{top}}$ and every $1\leq i\leq m$, it sends $\bar\alpha_i\mapsto\mathrm{tgt}(\alpha)$.
Hence $\tau_m^*\circ\operatorname{sl}'_m\simeq\iota^+\circ\ev_m^+$, and the arrow is induced by $\ev_m^+$.
\end{proof}

\begin{lemma}[Endomorphism attachments without top generators]
\label{lem:mocc-endomorphism-attachment-no-top}
Assume \lk{hypothesis.7.2.18}{Hypothesis\nobreakspace 7.2.18\null } with $E_{\mathrm{top}}=\varnothing$, so that $C=B$, and use the attachment $\widetilde C$, retraction $r_\omega$, and row $\widetilde V$ of \lk{construction.7.2.19}{Construction\nobreakspace 7.2.19\null }.
Then for every $u\in\Map(c_d,B)$, the map induced by $\widetilde V_{(1)}\to\Map(c_n,\widetilde C)_{\deg_\epsilon=1}$ and \lk{lemma.7.2.7}{Lemma\nobreakspace 7.2.7\null } gives an equivalence in $\Spa_{/E}$,
\[
  \fib_{\walkingid^* u}\Bigl((r_\omega)_*\colon\Map(c_n,\widetilde C)_{\deg_\epsilon=1}\longrightarrow\Map(c_n,B)\Bigr)
  \;\simeq\;
  \int_{e\in E}\Lift_d\bigl(B;\varphi(e),u\bigr).
\]
\end{lemma}
\begin{proof}[prf:mocc-endomorphism-attachment-no-top]
When $E_{\mathrm{top}}=\varnothing$, we have $\operatorname{Exp}_m=B$ for every $m\geq0$, so $V=\const(\Map(c_d,B))$ is Segal.
The equivalence $\Map(c_d,B)=(\Lseg V)_1\simeq\Map(c_n,B)$ of \lk{section*.180}{Theorem\nobreakspace 2.4.13\null \nobreakspace\textup{{\textup  {(c)}}\null }} respects the $d$-source maps, so it is inverse to $(\sigma_d^-)^*$ and equal to $\walkingid^*$ (\lk{lemma.1.1.32}{Lemma\nobreakspace 1.1.32\null }).
The slot inclusion $\operatorname{sl}_1$ identifies $\operatorname{Exp}_1^{\mathrm{one}}=B[(\varphi(e)^+)_{e\in E}]$ with $\widetilde{\operatorname{Exp}}_1$, so the unit of $\widetilde V$ gives equivalences over $E$ (\lk{section*.180}{Theorem\nobreakspace 2.4.13\null \nobreakspace\textup{{\textup  {(c)}}\null }}),
\[
  \Map\bigl(c_d,B[(\varphi(e)^+)_{e\in E}]\bigr)_{\deg_{\mathrm{new}}=1}
  \;\simeq\;\widetilde V_{(1)}
  \;\simeq\;\Map(c_n,\widetilde C)_{\deg_\epsilon=1}.
\]
By naturality of the unit in $r_{\mathrm{row}}$ and \lk{section*.713}{Lemma\nobreakspace 7.2.20\null \nobreakspace\textup{{\textup  {(ii)}}\null }}, these equivalences identify $(r_\omega)_*$ with the composite
\[
  \Map\bigl(c_d,B[(\varphi(e)^+)_{e\in E}]\bigr)_{\deg_{\mathrm{new}}=1}
  \xrightarrow{\ (r_1^{\mathrm{one}})_*\ }\Map(c_d,B)
  \xrightarrow[\ \simeq\ ]{\ \walkingid^*\ }\Map(c_n,B).
\]
Taking the fibre over $\walkingid^* u$ and applying \lk{lemma.7.2.7}{Lemma\nobreakspace 7.2.7\null } in dimension~$d$ yields the equivalence.
\end{proof}

\begin{proposition}[Codimension-one generators occur once]
\label{prop:mocc-penultimate-occurrences}
Let $n\geq2$, let $(Y,q)\in\Mol_n$, and let $e\in\Gen_{n-1}(Y)$.
Then
\[
  \fib_{\walkingid^*\gamma(e)}(\mu_Y)\;\simeq\;\ast.
\]
\end{proposition}
\begin{proof}[prf:mocc-penultimate-occurrences]
By \lk{corollary.7.2.4}{Corollary\nobreakspace 7.2.4\null }, it suffices to show $\Lift_n(Y;\walkingid^*\gamma(e),q)\simeq\ast$.
Set $d:=n-1$ and $E_{\mathrm{top}}:=\Gen_n(Y)$, and apply \lk{construction.7.2.19}{Construction\nobreakspace 7.2.19\null } to $K=\Gen(Y)$ with singleton $E=\{e\}$ and $\varphi(e)=\gamma(e)\colon c_d\to B=Y_{\leq d}$.

\emph{Case~$E_{\mathrm{top}}=\varnothing$.}
Then $(Y,q)\simeq\walkingid^*(Q,q_0)$ for a $d$-molecule $(Q,q_0)\in\Mol_d$ with $e\in\Gen_d(Q)$ (\lk{proposition.3.2.5}{Proposition\nobreakspace 3.2.5\null }).
By \lk{lemma.7.2.24}{Lemma\nobreakspace 7.2.24\null }, \lk{corollary.7.2.4}{Corollary\nobreakspace 7.2.4\null }, and the top-generator case (\lk{proposition.7.1.43}{Proposition\nobreakspace 7.1.43\null }) in dimension~$d$, we obtain the equivalences
\[
  \Lift_n\bigl(Y;\walkingid^*\gamma(e),q\bigr)\;\simeq\;\Lift_d\bigl(Q;\gamma(e),q_0\bigr)\;\simeq\;\fib_{\gamma(e)}(\mu_Q)\;\simeq\;\ast.
\]

\emph{Case~$E_{\mathrm{top}}\neq\varnothing$.}
By \lk{lemma.3.4.3}{Lemma\nobreakspace 3.4.3\null }, $E_{\mathrm{top}}$ is finite discrete and $q$ has top-generator degree $\vec 1:=(1,\ldots,1)\in\N^{E_{\mathrm{top}}}\setminus\{0\}$.
Form the bead-collapse data of \lk{construction.7.2.14}{Construction\nobreakspace 7.2.14\null } for $r_{\mathrm{row}}$ (\lk{lemma.7.2.21}{Lemma\nobreakspace 7.2.21\null }), and set $(u_-,u_+):=(q\sigma_d^-,q\sigma_d^+)\in V_0^2$.
With the incidence subsets $\operatorname{In}(Y),\operatorname{Out}(Y)$ and $\operatorname{In}(\alpha),\operatorname{Out}(\alpha)\subseteq\Gen_d(Y)$ ($\alpha\in E_{\mathrm{top}}$) of \lk{definition.3.4.6}{Definition\nobreakspace 3.4.6\null }, \lk{theorem.3.4.7}{Theorem\nobreakspace 3.4.7\null }\lk{section*.321}{\textup{{\textup  {(i)}}\null }}--\lk{section*.322}{\textup{{\textup  {(ii)}}\null }} shows that $\Gen_d(Y)$ is finite discrete and that $e$ has a unique producer in $E_{\mathrm{top}}\amalg\{-\}$ and a unique consumer in $E_{\mathrm{top}}\amalg\{+\}$, which are distinct if both lie in $E_{\mathrm{top}}$ by acyclicity.
Moreover, the indicator weight at $e$ (\lk{definition.2.4.15}{Definition\nobreakspace 2.4.15\null }, \lk{lemma.2.4.16}{Lemma\nobreakspace 2.4.16\null }, \lk{lemma.3.4.3}{Lemma\nobreakspace 3.4.3\null }) satisfies $\deg_e(u_-)=\mathbf 1_{e\in\operatorname{In}(Y)}$, $\deg_e(u_+)=\mathbf 1_{e\in\operatorname{Out}(Y)}$, and for every $\alpha\in E_{\mathrm{top}}$, $\deg_e(\mathrm{src}(\alpha))=\mathbf 1_{e\in\operatorname{In}(\alpha)}$ and $\deg_e(\mathrm{tgt}(\alpha))=\mathbf 1_{e\in\operatorname{Out}(\alpha)}$.

Fix $J\in\cJ_{\vec 1}$ with $b$ beads and a point $z=(z_1,\ldots,z_b;w_0,\ldots,w_b)\in V(J)(u_-,u_+)$, so that $w_0=u_-$ and $w_b=u_+$.

\emph{Step~1: $\deg_e(w_s)=\mathbf 1_{a\leq s\leq k}$ and $\deg_e(z_t)=\mathbf 1_{a<t\leq k}$.}
Because $J\in\cJ_{\vec 1}$, every $\alpha\in E_{\mathrm{top}}$ occurs with multiplicity~$1$ in a unique bead $\tau(\alpha)\in\{1,\ldots,b\}$.
Set $t_{\mathrm{prod}}:=\tau(\rho)\in\{1,\ldots,b\}$ if the producer of $e$ is $\rho\in E_{\mathrm{top}}$, and $t_{\mathrm{prod}}:=0$ if the producer is~$-$; set $t_{\mathrm{cons}}:=\tau(\sigma)\in\{1,\ldots,b\}$ if the consumer of $e$ is $\sigma\in E_{\mathrm{top}}$, and $t_{\mathrm{cons}}:=b+1$ if the consumer is~$+$.
For each $1\leq t\leq b$, evaluating $\deg_e$ on $w_{t-1}=\ev_0(z_t)$ and $w_t=\ev_{m_t}(z_t)$ via \lk{lemma.2.4.16}{Lemma\nobreakspace 2.4.16\null } (the $e$-coordinate of \lk{equation.6.2}{Equation\nobreakspace 6.2\null }) yields the identities
\[
  \deg_e(w_{t-1})=\deg_e(z_t)+\mathbf 1_{t=t_{\mathrm{cons}}},
  \qquad
  \deg_e(w_t)=\deg_e(z_t)+\mathbf 1_{t=t_{\mathrm{prod}}}.
\]
Subtracting gives $\deg_e(w_t)-\deg_e(w_{t-1})=\mathbf 1_{t=t_{\mathrm{prod}}}-\mathbf 1_{t=t_{\mathrm{cons}}}$, and telescoping from $\deg_e(w_0)=\mathbf 1_{t_{\mathrm{prod}}=0}$ gives, for every $0\leq s\leq b$ and every $1\leq t\leq b$,
\[
  \deg_e(w_s)=\mathbf 1_{t_{\mathrm{prod}}\leq s}-\mathbf 1_{t_{\mathrm{cons}}\leq s},
  \qquad
  \deg_e(z_t)=\mathbf 1_{t_{\mathrm{prod}}\leq t-1}-\mathbf 1_{t_{\mathrm{cons}}\leq t}.
\]
If $t_{\mathrm{cons}}\leq t_{\mathrm{prod}}$, then $1\leq t_{\mathrm{cons}}\leq t_{\mathrm{prod}}\leq b$ and the second identity at $t=t_{\mathrm{cons}}$ gives $\deg_e(z_{t_{\mathrm{cons}}})=-1<0$, a contradiction.
Hence $0\leq t_{\mathrm{prod}}<t_{\mathrm{cons}}\leq b+1$.
Set $a:=t_{\mathrm{prod}}$ and $k:=t_{\mathrm{cons}}-1$, so that $0\leq a\leq k\leq b$; for every $0\leq s\leq b$ we have $\deg_e(w_s)=\mathbf 1_{a\leq s\leq k}$, and for every $1\leq t\leq b$ we have $\deg_e(z_t)=\mathbf 1_{a<t\leq k}$.

\emph{Step~2: $\Lift_d(M;\gamma(e),x)$ is $\ast$ if $\deg_e(x)=1$ and $\varnothing$ if $\deg_e(x)=0$.}
Let $M$ be either $B$ or $\operatorname{Exp}_{m_t}$ (with $1\leq t\leq b$), and let $x\in\Map(c_d,M)$ have intrinsic $d$-molecule support $h_x\colon S_x\inertto M$.
Set $F_x:=\fib_e(\Gen_d(h_x)\colon\Gen_d(S_x)\to\Gen_d(M))$, which is a finite discrete set of cardinality $\deg_e(x)$ by \lk{lemma.3.4.3}{Lemma\nobreakspace 3.4.3\null }.
By \lk{corollary.7.2.6}{Corollary\nobreakspace 7.2.6\null } in dimension~$d$ with $k=d$, the fibre over $e$ gives
\[
  \Lift_d\bigl(M;\gamma(e),x\bigr)\;\simeq\;\fib_e\bigl(\Gen_d(S_x)\to\Gen_d(M)\bigr)\mathop{\times}_{\Map(c_d,S_x)}\Occ(S_x)\;\simeq\;\coprod_{e'\in F_x}\fib_{\gamma(e')}(\mu_{S_x}).
\]
For every $e'\in F_x$, the fibre $\fib_{\gamma(e')}(\mu_{S_x})$ is contractible by \lk{proposition.7.1.43}{Proposition\nobreakspace 7.1.43\null } in dimension~$d$, so $\Lift_d(M;\gamma(e),x)$ is $\varnothing$ when $\deg_e(x)=0$ and $\ast$ when $\deg_e(x)=1$.

\emph{Step~3: $F_J(z)\simeq\ast$.}
By \lk{proposition.7.2.23}{Proposition\nobreakspace 7.2.23\null } together with Steps~1 and~2, $\overline D_z$ on $\Lambda_b$ takes value $\ast$ on the nonempty contiguous sub-interval $\mathrm{jt}_a\leftarrow\mathrm{bd}_{a+1}\to\mathrm{jt}_{a+1}\leftarrow\cdots\leftarrow\mathrm{bd}_k\to\mathrm{jt}_k$ and $\varnothing$ everywhere else, whence
\[
  F_J(z)\;\simeq\;\colim_{\Lambda_b}\overline D_z\;\simeq\;\ast.
\]

\emph{Step~4: conclusion.}
For every $J\in\cJ_{\vec 1}$, the map $(\widehat r_{\mathrm{row},!})_J(u_-,u_+)\colon(\operatorname{fgt}^{\op}_!\widetilde V(u_-,u_+))(J)\to V(J)(u_-,u_+)$ has contractible fibres by Step~3 and is therefore an equivalence.
Taking $\colim_{\cJ_{\vec 1}^{\op}}$ (\lk{lemma.7.2.15}{Lemma\nobreakspace 7.2.15\null }) shows that
\[
  (\Lseg r_{\mathrm{row}})_{1,(\vec 1,1)}(u_-,u_+)\colon(\Lseg\widetilde V)_{1,(\vec 1,1)}(u_-,u_+)\xrightarrow{\;\simeq\;}(\Lseg V)_{1,\vec 1}(u_-,u_+)
\]
is an equivalence.
By \lk{section*.713}{Lemma\nobreakspace 7.2.20\null \nobreakspace\textup{{\textup  {(ii)}}\null }}, it is the restriction of $(r_\omega)_*\colon\Map(c_n,\widetilde C)_{\deg_\epsilon=1}\to\Map(c_n,Y)$ to the cells over $(\vec 1,u_-,u_+)\in\N^{E_{\mathrm{top}}}\times V_0^2$.
The cell $q$ lies over this point, so $(r_\omega)_*$ has contractible fibre over $q$.
For $x=\walkingid^*\gamma(e)$, we have $\widetilde C=Y[x^+]$ with $\omega_e=x^+$ and $r_\omega=r_x$, so this fibre is $\Lift_n(Y;\walkingid^*\gamma(e),q)$ (\lk{definition.7.2.1}{Definition\nobreakspace 7.2.1\null }).
\end{proof}

\needspace{12\baselineskip}
\subsection{Lower-dimensional descent and generators occurring once}
\label{sec:mocc-lower}

The cases $0\leq k<n-1$ follow by induction on $n$ from \lk{proposition.7.2.34}{Proposition\nobreakspace 7.2.34\null }, whose proof computes the fibres $F_J(z)$ of the bead collapse by \lk{lemma.7.2.29}{Lemma\nobreakspace 7.2.29\null } and glues them by \lk{lemma.7.2.31}{Lemma\nobreakspace 7.2.31\null }.

\begin{hypothesis}[Lower-dimensional endomorphism-attachment data]
\label{hyp:mocc-lower-row-data}
Let $n\geq2$, set $d:=n-1$, and fix $0\leq k<d$.
Let $K\in\Cpd_n$ have finite discrete top generators $E_{\mathrm{top}}:=\Gen_n(K)$, and set $B:=\Free(K_{\leq d})$, $C:=\Free(K)$, and $E:=\Gen_k(K)$.
Let $\varphi=\gamma_{B,k}:=(\walkingid^{d-k})^*\circ\gamma_{K_{\leq d},k}\colon E\to\Map(c_d,B)$ be the identity-extended $k$-generator map (\lk{notation.7.2.5}{Notation\nobreakspace 7.2.5\null }), and form the endomorphism-attachment data of \lk{construction.7.2.19}{Construction\nobreakspace 7.2.19\null } for $(K,E,\varphi)$ (expanded categories $\operatorname{Exp}_m,\widetilde{\operatorname{Exp}}_m,\operatorname{Exp}_m^{\mathrm{one}}$, partial last rows $V,\widetilde V$, row retraction $r_{\mathrm{row}}\colon\widetilde V\to V$, and single-slot inclusions $\operatorname{sl}_i$).
When $E_{\mathrm{top}}\neq\varnothing$ and $\vec d\in\N^{E_{\mathrm{top}}}\setminus\{0\}$, form the bead-collapse data of \lk{construction.7.2.14}{Construction\nobreakspace 7.2.14\null } for $r_{\mathrm{row}}$ (with mate $\widehat r_{\mathrm{row},!}$, fibre spaces $F_J(z)$, fibre diagrams $D_z$, and collapsed diagrams $\overline D_z$) and endow $\widetilde V|_{\cJ_{(\vec d,1)}^{\op}}$ and $D_z$ with the $E$-labelling $\operatorname{lab}$ of \lk{construction.7.2.19}{Construction\nobreakspace 7.2.19\null }.
\end{hypothesis}

\begin{lemma}[Functoriality and pullback presentation of support generators]
\label{lem:mocc-support-generator-pullback}
Assume \lk{hypothesis.7.2.26}{Hypothesis\nobreakspace 7.2.26\null }, and let $\mathrm{El}(V)\to\Delta^{\op}$ be the left fibration classifying $V\colon\Delta^{\op}\to\Spa$.
Assigning to each $([m],z)\in\mathrm{El}(V)$ the intrinsic $d$-molecule support $h_z\colon S_z\inertto\operatorname{Exp}_m$ defines a covariant functor $\mathrm{El}(V)\to\Fun([1],\Catn{d})$ sending a morphism $\theta^{\op}\colon([m],z)\to([m'],\theta^*(z))$ ($\theta\colon[m']\to[m]$ in $\Delta$) to the active factor $a_\theta\colon S_z\actto S_{\theta^*(z)}$ covering $\theta^*$.
Moreover, $(a_\theta)_{\leq d-1}$ is inert over $K_{\leq d-1}$, so applying $\Gen_k$ yields a functor $\mathrm{El}(V)\to\Spa_{/E}$, $([m],z)\mapsto\Gen_k(S_z)$, together with a natural equivalence in $\Fun(\mathrm{El}(V),\Spa)$,
\begin{equation}\label{eq:mocc-support-gen-pullback}
  \Gen_k(S_z)\;\simeq\;E\mathop{\times}_{\Map(c_d,\operatorname{Exp}_m)}\Map(c_d,S_z),
\end{equation}
formed along $\gamma_{B,k}\colon E\to\Map(c_d,B)\to\Map(c_d,\operatorname{Exp}_m)$ and $(h_z)_*$.
Write $\operatorname{SGen}_k\to V\times\const(E)$ for the simplicial space classified by $([m],z)\mapsto\Gen_k(S_z)$ via straightening; its fibre over $z\in V_m$ is $\Gen_k(S_z)$, with transition maps $\Gen_k(a_\theta)$.
\end{lemma}
\begin{proof}[prf:mocc-support-generator-pullback]
In the left fibration $\mathrm{El}(V)\to\Delta^{\op}$ classifying $V$, a morphism $([m],z)\to([m'],z')$ covers $\theta^{\op}\colon[m]\to[m']$ ($\theta\colon[m']\to[m]$ in $\Delta$) with $\theta^*(z)\simeq z'$, so $\operatorname{Exp}_\bullet$ acts covariantly via $\theta^*\colon\operatorname{Exp}_m\to\operatorname{Exp}_{m'}$.
By \lk{lemma.7.2.2}{Lemma\nobreakspace 7.2.2\null }, assigning $([m],z)\mapsto(h_z\colon S_z\inertto\operatorname{Exp}_m)$ defines a covariant functor $\mathrm{El}(V)\to\Fun([1],\Catn{d})$ sending $\theta^{\op}$ to the active factor $a_\theta\colon S_z\actto S_{\theta^*(z)}$ covering $\theta^*$.
Because $(\theta^*)_{\leq d-1}\simeq\id_{B_{\leq d-1}}$ is inert (\lk{section*.575}{Lemma\nobreakspace 6.2.8\null \nobreakspace\textup{{\textup  {(ii)}}\null }}) and truncation preserves inertness (\lk{section*.93}{Lemma\nobreakspace 1.2.17\null \nobreakspace\textup{{\textup  {(i)}}\null }}), right cancellation (\lk{section*.86}{Proposition\nobreakspace 1.2.15\null \nobreakspace\textup{{\textup  {(iv)}}\null }}) makes $(a_\theta)_{\leq d-1}$ inert, hence realized by a computad map in $\Cpd_{d-1}$ over $K_{\leq d-1}$ (\lk{theorem.2.6.2}{Theorem\nobreakspace 2.6.2\null }).
Applying $\Gen_k$ ($k<d$) yields a functor $\mathrm{El}(V)\to\Spa_{/E}$.
Moreover, for every $([m],z)\in\mathrm{El}(V)$, combining cartesian generator loci (\lk{lemma.2.6.6}{Lemma\nobreakspace 2.6.6\null }) for $h_z\colon S_z\inertto\operatorname{Exp}_m$ with active--inert orthogonality (\lk{proposition.1.2.15}{Proposition\nobreakspace 1.2.15\null }) for $\walkingid^{d-k}\colon c_d\actto c_k$ (\lk{section*.91}{Corollary\nobreakspace 1.2.16\null \nobreakspace\textup{{\textup  {(ii)}}\null }}) exhibits the natural pullback \lk{equation.7.1}{Equation\nobreakspace 7.1\null } in $\Fun(\mathrm{El}(V),\Spa)$.
\end{proof}

\begin{lemma}[Degree additivity for free cell attachments]
\label{lem:mocc-degree-additivity}
Let $d\geq1$.
\begin{enumerate}[label=\textup{(\roman*)}]
  \item\ilb{item:mocc-degree-additivity-single}
    Let $B\in\Catn{d-1}$, let $E_S$ be a finite discrete space, and let $S=B[\pi]\in\Catn{d}$ be a free $d$-cell attachment along $\pi\colon E_S\to\Map(\partial c_d,B)$ (\lk{definition.2.1.1}{Definition\nobreakspace 2.1.1\null }), with universal grading $g_\pi\colon S\to\Bdeloop{d}\mathbb F(E_S)$ (\lk{section*.178}{Theorem\nobreakspace 2.4.13\null \nobreakspace\textup{{\textup  {(a)}}\null }}).
    For every commutative monoid $M\in\CMon(\Spa)$ with $M^\times\simeq\ast$, restriction along $\gamma_\pi\colon E_S\to\Map(c_d,S)$ induces a natural equivalence
    \[
      \Map_{\Catn{d}}\bigl(S,\Bdeloop{d}M\bigr)
      \xrightarrow{\ \simeq\ }
      \Map_{\Spa}(E_S,M)
      \qquad\textnormal{(\lk{definition.2.3.10}{Definition\nobreakspace 2.3.10\null })},
    \]
    under which every functor $F\colon S\to\Bdeloop{d}M$ factors canonically as $F\simeq\Bdeloop{d}(\overline{F_*\circ\gamma_\pi})\circ g_\pi$, where $\overline{F_*\circ\gamma_\pi}\colon\mathbb F(E_S)\to M$ is the unique $\CMon(\Spa)$-extension of $F_*\circ\gamma_\pi$.
    For every $d$-cell $s\colon c_d\to S$, let $m_g(s)$ be the $g$-component of $[(g_\pi)_*(s)]$ under $\pi_0\mathbb F(E_S)\cong\N^{E_S}$.
These are the weighted degrees $\deg_{\mathbf 1_g}(s)$ (\lk{definition.2.4.15}{Definition\nobreakspace 2.4.15\null }).
There is an equality in $\pi_0M$, natural in $M$,
    \[
      [F_*(s)]\;=\;\sum_{g\in E_S}m_g(s)\cdot \bigl[F_*\bigl(\gamma_\pi(g)\bigr)\bigr].
    \]
  \item\ilb{item:mocc-degree-additivity-family}
    Let $\cB$ be a small $\infty$-category, let $E\in\Spa$, let $S_{(-)}\colon\cB\to\Catn{d}$ be a diagram whose value $S(b)=B_b[\pi_b]$ at every $b\in\cB$ is a free $d$-cell attachment over some $B_b\in\Catn{d-1}$ with finite discrete attaching space $E_b$ (and attached-cell map $\gamma_b=\gamma_{\pi_b}\colon E_b\to\Map(c_d,S(b))$), and let $s_{(-)},u_{(-)}\colon\const_{\cB}(c_d)\Rightarrow S_{(-)}$ and $F\colon S_{(-)}\Rightarrow\const_{\cB}(\Bdeloop{d}\mathbb F(E))$ be natural transformations in $\Fun(\cB,\Catn{d})$.
    Assume that for every $b\in\cB$:
    \begin{itemize}
      \item $u_b=\gamma_b(g_b)$ for a generator $g_b\in E_b$ with multiplicity $m_{g_b}(s_b)=1$ in $s_b$ and total degree $\deg(F_b(u_b))=1$ (i.e.\ $F_b(u_b)\in\mathbb F(E)_{\deg=1}\simeq E$); and
      \item every other generator $g\in E_b\setminus\{g_b\}$ satisfies $F_b(\gamma_b(g))\in\mathbb F(E)_{\deg=0}\simeq\ast$.
    \end{itemize}
    Then $F\circ s_{(-)}$ factors through $\mathbb F(E)_{\deg=1}\simeq E\hookrightarrow\mathbb F(E)$ and there is a canonical equivalence
    \[
      F\circ s_{(-)}\;\simeq\;F\circ u_{(-)}
      \qquad\textnormal{in }\Fun(\cB,E).
    \]
\end{enumerate}
\end{lemma}
\begin{proof}[prf:mocc-degree-additivity]
\emph{Assertion~\lk{section*.721}{\textup{{\textup  {(i)}}\null }}.}
By \lk{construction.2.3.6}{Construction\nobreakspace 2.3.6\null } and \lk{definition.2.3.10}{Definition\nobreakspace 2.3.10\null }, $(G_M)_{m_1,\dots,m_{d-1},0}=M^0=\ast$, so $(\Bdeloop{d}M)_{\leq d-1}\simeq\{\bullet\}$ (\lk{lemma.2.3.8}{Lemma\nobreakspace 2.3.8\null }).
Hence $\Map(T,\Bdeloop{d}M)\simeq\ast$ for every $T\in\Catn{d-1}$ (\lk{section*.72}{Lemma\nobreakspace 1.1.29\null \nobreakspace\textup{{\textup  {(iii)}}\null }}).
Because $B,\partial c_d\in\Catn{d-1}$, mapping the defining pushout $S=B\amalg_{E_S\times\partial c_d}(E_S\times c_d)$ (\lk{definition.2.1.1}{Definition\nobreakspace 2.1.1\null }) into $\Bdeloop{d}M$ yields a natural equivalence
\[
  \mathrm{ev}_{\gamma_\pi}\colon\Map_{\Catn{d}}\bigl(S,\Bdeloop{d}M\bigr)
  \xrightarrow{\ \simeq\ }
  \Map_{\Spa}\bigl(E_S,\Map(c_d,\Bdeloop{d}M)\bigr)
  \;\simeq\;
  \Map_{\Spa}(E_S,M)
\]
(\lk{lemma.1.1.9}{Lemma\nobreakspace 1.1.9\null }, \lk{definition.2.3.10}{Definition\nobreakspace 2.3.10\null }).
By \lk{construction.2.3.20}{Construction\nobreakspace 2.3.20\null } and \lk{lemma.2.3.21}{Lemma\nobreakspace 2.3.21\null }, the universal grading $g_\pi\colon S\to\Bdeloop{d}\mathbb F(E_S)$ (\lk{section*.178}{Theorem\nobreakspace 2.4.13\null \nobreakspace\textup{{\textup  {(a)}}\null }}) restricts along $\gamma_\pi$ to the generator inclusion $E_S\hookrightarrow\mathbb F(E_S)$ (\lk{notation.2.3.4}{Notation\nobreakspace 2.3.4\null }), so the composite $\Bdeloop{d}(\overline{F_*\circ\gamma_\pi})\circ g_\pi$ has the same image as $F$ under $\mathrm{ev}_{\gamma_\pi}$, hence is canonically equivalent to $F$, naturally in $M$.
Evaluating at $s\colon c_d\to S$ gives $F_*(s)\simeq\overline{F_*\circ\gamma_\pi}((g_\pi)_*(s))$ in $M$.
The free monoid has $\pi_0\mathbb F(E_S)\cong\N^{E_S}$ (\lk{notation.2.3.4}{Notation\nobreakspace 2.3.4\null }).
The map $\mathbb F(E_S)\to\N$ induced by the weight $\mathbf 1_g\colon E_S\to\N$ factors on components through projection to the $g$-coordinate.
Postcomposing $g_\pi$ with its delooping gives the weight-$\mathbf 1_g$ grading (\lk{lemma.2.4.14}{Lemma\nobreakspace 2.4.14\null }).
Thus the coordinates of $[(g_\pi)_*(s)]$ are $m_g(s)=\deg_{\mathbf 1_g}(s)$.
On components, $\pi_0(\overline{F_*\circ\gamma_\pi})$ is the monoid map with generator values $[F_*(\gamma_\pi(g))]$, which gives the asserted formula.

\emph{Assertion~\lk{section*.722}{\textup{{\textup  {(ii)}}\null }}.}
For a space $X$, write $\deg_X\colon\mathbb F(X)\to\N$ for the monoid map extending the constant weight $1$ on $X$ (\lk{notation.2.3.4}{Notation\nobreakspace 2.3.4\null }).
Put $w=\Bdeloop{d}(\deg_E)\circ F$.
By~\lk{section*.721}{\textup{{\textup  {(i)}}\null }} applied at $M=\N$, for every $b\in\cB$ we have
\[
  w_b(s_b)=m_{g_b}(s_b)\cdot 1+\sum_{g\in E_b\setminus\{g_b\}}m_g(s_b)\cdot 0=1=w_b(u_b)\in\N.
\]
Let $\Spa_0\subseteq\Spa$ be the small full subcategory spanned by the two objects $\{\ast,E\}$, so that $\Map_{\Spa_0}(\ast,X)\simeq X$ naturally in $X\in\Spa_0$.
For $X\in\Spa_0$ and $b\in\cB^{\op}$, define the fibre
\[
  \mathcal M_X(b):=\fib_{w_b}\Bigl(\Map_{\Catn{d}}\bigl(S(b),\Bdeloop{d}\mathbb F(X)\bigr)\xrightarrow{\ \Bdeloop{d}(\deg_X)_*\ }\Map_{\Catn{d}}\bigl(S(b),\Bdeloop{d}\N\bigr)\Bigr),
\]
assembling into a functor $\mathcal M_{(-)}\colon\Spa_0\to\Fun(\cB^{\op},\Spa)$.
Because $\N$ is discrete and both $s_{(-)}^*(w)$ and $u_{(-)}^*(w)$ evaluate to $1\in\N$ at every $b\in\cB^{\op}$, both are canonically equivalent to $\const_{\cB^{\op}}(1)$ in $\Fun(\cB^{\op},\N)$.
Taking fibres over $w$ and $\const_{\cB^{\op}}(1)$ of precomposition with $s_{(-)}$ and $u_{(-)}$ therefore defines natural transformations
\[
  \ev_s,\ev_u\colon\mathcal M_{(-)}\Longrightarrow\const_{\cB^{\op}}\bigl(\fib_1(\mathbb F(-)\to\N)\bigr)\simeq\const_{\cB^{\op}}\bigl(\Map_{\Spa_0}(\ast,-)\bigr)
\]
in $\Fun(\Spa_0,\Fun(\cB^{\op},\Spa))$ (\lk{notation.2.3.4}{Notation\nobreakspace 2.3.4\null }).

For every $X\in\Spa_0$ and $b\in\cB^{\op}$,~\lk{section*.721}{\textup{{\textup  {(i)}}\null }} identifies $\mathcal M_X(b)$ with
\[
  \prod_{g\in E_b}\fib_{w_b(\gamma_b(g))}\bigl(\mathbb F(X)\to\N\bigr)
  \;\simeq\;
  X\times\prod_{g\in E_b\setminus\{g_b\}}\ast
  \;\simeq\;
  X
\]
via evaluation at $u_b=\gamma_b(g_b)$ (since $\fib_0(\mathbb F(X)\to\N)\simeq\ast$ and $\fib_1(\mathbb F(X)\to\N)\simeq X$ by \lk{notation.2.3.4}{Notation\nobreakspace 2.3.4\null }).
Hence $\ev_u$ is a pointwise equivalence, and therefore an equivalence in $\Fun(\Spa_0,\Fun(\cB^{\op},\Spa))\simeq\Fun(\cB^{\op},\Fun(\Spa_0,\Spa))$.
Since $\cB$ is small, $\const_{\cB^{\op}}\dashv\lim_{\cB^{\op}}$ on $\Fun(\Spa_0,\Spa)$ (where limits are computed pointwise, dual of \cite[{Proposition~7.1.8.2, \href{https://kerodon.net/tag/05QG}{Tag\nobreakspace 05QG}}]{Lur18}) together with the Yoneda lemma on $\Spa_0$ (\cite[{Proposition~8.3.1.3, \href{https://kerodon.net/tag/03M5}{Tag\nobreakspace 03M5}}]{Lur18}) yields
\begin{equations*}[rL]
  \operatorname{End}_{\Fun(\cB^{\op},\Fun(\Spa_0,\Spa))}\Bigl(\const_{\cB^{\op}}\bigl(\Map_{\Spa_0}(\ast,-)\bigr)\Bigr)
  &\;\simeq\;\Map_{\Fun(\Spa_0,\Spa)}\Bigl(\Map_{\Spa_0}(\ast,-),\,\lim_{\cB^{\op}}\const_{\cB^{\op}}\bigl(\Map_{\Spa_0}(\ast,-)\bigr)\Bigr)\\
  &\;\simeq\;\lim_{\cB^{\op}}\Map_{\Spa_0}(\ast,\ast)\;\simeq\;\ast.
\end{equations*}
Consequently $\ev_s\circ\ev_u^{-1}\simeq\id$, so $\ev_s\simeq\ev_u$ in $\Fun(\Spa_0,\Fun(\cB^{\op},\Spa))$.

Evaluating at $X=E\in\Spa_0$ and taking $\lim_{\cB^{\op}}$ yields an equivalence $\lim_{\cB^{\op}}\ev_{s,E}\simeq\lim_{\cB^{\op}}\ev_{u,E}$.
Under the natural identification $\Map_{\Fun(\cB,\Catn{d})}(A,\const_{\cB}(D))\simeq\lim_{b\in\cB^{\op}}\Map_{\Catn{d}}(A(b),D)$ (by $\colim_{\cB}\dashv\const_{\cB}$), $F$ is a point of $\lim_{\cB^{\op}}\mathcal M_E$ whose images under $\lim_{\cB^{\op}}\ev_{s,E}$ and $\lim_{\cB^{\op}}\ev_{u,E}$ in $\Map(\abs{\cB},E)$ are $F\circ s_{(-)}$ and $F\circ u_{(-)}$. Here we use the canonical equivalence $\abs{\cB^{\op}}\simeq\abs{\cB}$ and the identification of functors $\cB\to E$ with maps $\abs{\cB}\to E$.
Hence $F\circ s_{(-)}\simeq F\circ u_{(-)}$ in $\Fun(\cB,E)$.
\end{proof}

\begin{lemma}[Fibres of the expanded row are support generators]
\label{lem:mocc-natural-lift-support}
Assume \lk{hypothesis.7.2.26}{Hypothesis\nobreakspace 7.2.26\null } with $E_{\mathrm{top}}\neq\varnothing$ and $\vec d\in\N^{E_{\mathrm{top}}}\setminus\{0\}$, with $\operatorname{SGen}_k\to V\times\const(E)$ as in \lk{lemma.7.2.27}{Lemma\nobreakspace 7.2.27\null }.
Assume that for every $Q\in\Mol_d$ and every $e'\in\Gen_k(Q)$, the fibre $\fib_{(\walkingid^{d-k})^*\gamma(e')}(\mu_Q)$ is contractible.
By \lk{section*.569}{Lemma\nobreakspace 6.2.2\null \nobreakspace\textup{{\textup  {(i)}}\null }}, each $\widetilde J\in\cJ_{(\vec d,1)}$ (\lk{notation.7.2.8}{Notation\nobreakspace 7.2.8\null }) has a unique bead $\Delta^{m(\widetilde J)}$ containing an edge of $\epsilon$-label~$1$, its \emph{$\epsilon$-bead}, and every morphism of $\cJ_{(\vec d,1)}$ sends $\epsilon$-bead into $\epsilon$-bead; restriction to $\epsilon$-beads defines the \emph{$\epsilon$-bead functor} $\beta_\epsilon\colon\cJ_{(\vec d,1)}\to\Delta$, $\widetilde J\mapsto[m(\widetilde J)]$.
For each $\widetilde J\in\cJ_{(\vec d,1)}$ and each $z\in V(\operatorname{fgt}(\widetilde J))$, restrict $z$ along the contraction $\pi_*(\widetilde J)\to\operatorname{fgt}(\widetilde J)$ of \lk{construction.7.2.9}{Construction\nobreakspace 7.2.9\null }, and write $z_{\widetilde J}\in V_{m(\widetilde J)}$ for the component of the restriction on the $\epsilon$-bead.
By \lk{section*.695}{Lemma\nobreakspace 7.2.10\null \nobreakspace\textup{{\textup  {(ii)}}\null }}, $r_{\mathrm{row}}$ sends the component on the $\epsilon$-bead of every $\hat z\in D_z(\widetilde J)$ to $z_{\widetilde J}$.
Then there is a natural transformation
\[
  \widetilde\Psi_{\mathrm{neck}}\colon\widetilde V|_{\cJ_{(\vec d,1)}^{\op}}\Longrightarrow(\beta_\epsilon^{\op})^*\operatorname{SGen}_k
  \qquad\text{in }\Fun\bigl(\cJ_{(\vec d,1)}^{\op},\Spa\bigr)_{/(\beta_\epsilon^{\op})^*V_\bullet\times\const(E)}
\]
whose induced map on fibres over every $\widetilde J\in\cJ_{(\vec d,1)}$ and every $z\in V(\operatorname{fgt}(\widetilde J))$ is an equivalence $D_z(\widetilde J)\xrightarrow{\simeq}\Gen_k(S_{z_{\widetilde J}})$ in $\Spa_{/E}$.
\end{lemma}
\begin{proof}[prf:mocc-natural-lift-support]
For $\widetilde J\in\cJ_{(\vec d,1)}$, write $m$ for the length of its $\epsilon$-bead and $i$ for the slot of the edge of $\epsilon$-degree~$1$ in this bead.
Let $\cB\to\cJ_{(\vec d,1)}^{\op}$ be the left fibration classifying $\widetilde V|_{\cJ_{(\vec d,1)}^{\op}}$, whose objects are the pairs $(\widetilde J,\hat z)$ with $\hat z\in\widetilde V(\widetilde J)$.
For such a pair, let $\hat z_\epsilon\in\widetilde V_m$ be the component of $\hat z$ on the $\epsilon$-bead, and put $z_\epsilon:=r_m(\hat z_\epsilon)\in V_m$.
Both cells are natural on $\cB$.

\emph{Step~1: the grading of the $\epsilon$-bead.}
Let $M:=\mathbb F(E)$, let $\mathrm{gen}\colon E\simeq M_{\deg=1}\hookrightarrow M$ be the inclusion of the generators (\lk{notation.2.3.4}{Notation\nobreakspace 2.3.4\null }), and let
\[
  \rho_m\colon\widetilde{\operatorname{Exp}}_m\longrightarrow\Bdeloop{d}(M^m)
\]
be the projection of the row grading to the new labels (\lk{section*.179}{Theorem\nobreakspace 2.4.13\null \nobreakspace\textup{{\textup  {(b)}}\null }}).
The sum of the $\epsilon$-degrees before a vertex defines a map $\lambda\colon[m]\to[1]$ on the vertices of the $\epsilon$-bead, with $\lambda(a)=0$ for $a<i$ and $\lambda(a)=1$ for $a\geq i$.
It is natural in $\widetilde J$, because maps of graded necklaces preserve degrees and outer endpoints.
The induced map $\iota:=\lambda^*\colon M\to M^m$ inserts its argument in slot~$i$ and $0$ in the other slots (\lk{construction.2.3.6}{Construction\nobreakspace 2.3.6\null }), so it is a monomorphism because $M_{\deg=0}\simeq\ast$.

Let $\Omega\colon\const(E)\Rightarrow\widetilde V_m$ be the composite of $e\mapsto\bar\omega_{e,1}\in\widetilde V_1$ with $\lambda^*$, so that $\Omega(e)\simeq\bar\omega_{e,i}$ (\lk{section*.179}{Theorem\nobreakspace 2.4.13\null \nobreakspace\textup{{\textup  {(b)}}\null }}).
We claim that there are natural homotopies
\[
  \rho_m(\hat z_\epsilon)\simeq\iota\bigl(\mathrm{gen}(\operatorname{lab}(\hat z))\bigr),
  \qquad
  \rho_m\circ\Omega\simeq\iota\circ\mathrm{gen},
  \qquad
  r_m\circ\Omega\simeq\mathrm{in}_m\circ\gamma_{B,k}.
\]
For the last two, apply $\lambda^*$ to the values $\rho_1(\bar\omega_{e,1})\simeq\mathrm{gen}(e)$ and $r_1(\bar\omega_{e,1})\simeq\mathrm{in}_1\gamma_{B,k}(e)$ (\lk{section*.180}{Theorem\nobreakspace 2.4.13\null \nobreakspace\textup{{\textup  {(c)}}\null }}, \lk{section*.712}{Lemma\nobreakspace 7.2.20\null \nobreakspace\textup{{\textup  {(i)}}\null }}).
For the first, let $T$ be the underlying necklace of $\widetilde J$, and let $[N]$ be its ordered set of vertices.
Let $p\colon[N]\to[1]$ be the sum of the $\epsilon$-degrees before a vertex, which extends $\lambda$, and let $\ell\colon[1]\to[N]$ be the inclusion of the two outer endpoints.
Both maps are natural in $\widetilde J$, and $p\ell=\id$.
By the Segal condition for $G_M^{(1)}$ (\lk{lemma.2.3.8}{Lemma\nobreakspace 2.3.8\null }), the grading of necklaces is a natural map $A\colon\widetilde V(\widetilde J)\to G_M^{(1)}(T)\simeq M^N$.
On $\widetilde V(\widetilde J)$, the coordinates of $A$ at all edges except the one of $\epsilon$-degree~$1$ have degree~$0$ (\lk{section*.168}{Notation\nobreakspace 2.4.7\null \nobreakspace\textup{{\textup  {(1)}}\null }}).
Hence $A$ factors uniquely through the monomorphism $p^*\colon M\hookrightarrow M^N$, and the factor is $\ell^*A$ because $\ell^*p^*=\id$.
Since $\ell^*$ is edge multiplication, $\ell^*A\simeq\mathrm{gen}\circ\operatorname{lab}$ (\lk{section*.711}{Construction\nobreakspace 7.2.19\null \nobreakspace\textup{{\textup  {(4)}}\null }}).
Restricting $A\simeq p^*\ell^*A$ to the $\epsilon$-bead proves the claim.

\emph{Step~2: the selected generator.}
By \lk{lemma.7.2.2}{Lemma\nobreakspace 7.2.2\null }, applied first to $\hat z_\epsilon$ and then to the composite of its inert factor with $r_m$, there are functorial factorizations on $\cB$,
\[
  c_d\xactto[s]S\xinertto[j]\widetilde{\operatorname{Exp}}_m,
  \qquad
  S\xactto[q]S_{z_\epsilon}\xinertto[h]\operatorname{Exp}_m,
  \qquad
  hq\simeq r_mj,
\]
where $(S_{z_\epsilon},h)$ is the support of $z_\epsilon$ in \lk{lemma.7.2.27}{Lemma\nobreakspace 7.2.27\null }, because $qs$ is active.
The category $S$ is free (\lk{corollary.2.6.8}{Corollary\nobreakspace 2.6.8\null }), so $(S,s)$ is a $d$-molecule (\lk{definition.3.1.1}{Definition\nobreakspace 3.1.1\null }).
Hence $\Gen_d(S)$ is finite discrete, and each of its elements has multiplicity~$1$ in $s$ (\lk{lemma.3.4.3}{Lemma\nobreakspace 3.4.3\null }).

Form the pullback in $\Fun(\cB,\Spa)$ along $\Omega$ and $j_*$,
\[
  U:=E\mathop{\times}_{\Map(c_d,\widetilde{\operatorname{Exp}}_m)}\Map(c_d,S).
\]
By \lk{lemma.2.6.6}{Lemma\nobreakspace 2.6.6\null }, its value at $(\widetilde J,\hat z)$ is the space of those generators in $\Gen_d(S)$ which $j$ sends into $E\times\{i\}$.
For $1\leq a\leq m$, the number of generators of $S$ over $E\times\{a\}$ is the $\epsilon$-degree of $\hat z_\epsilon$ in slot~$a$ (\lk{section*.721}{Lemma\nobreakspace 7.2.28\null \nobreakspace\textup{{\textup  {(i)}}\null }}), which is $1$ for $a=i$ and $0$ otherwise.
Thus $U\simeq\const(\ast)$.
Its section consists of natural transformations $e_U\colon\const(\ast)\Rightarrow\const(E)$ and $u\colon\const(c_d)\Rightarrow S$ with a homotopy $j\circ u\simeq\Omega(e_U)$, and at each object $u$ is the cell of the unique generator over $E\times\{i\}$.

\emph{Step~3: the label of the selected generator.}
We show that $e_U\simeq\operatorname{lab}$ in $\Fun(\cB,E)$.
By Step~2, $\rho_mj$ sends every $d$-generator of $S$ into the image of $\iota$, so $\rho_mj$ factors pointwise through $\Bdeloop{d}(\iota)$ (\lk{section*.721}{Lemma\nobreakspace 7.2.28\null \nobreakspace\textup{{\textup  {(i)}}\null }}).
The functor $\Bdeloop{d}(\iota)$ is a monomorphism, because its nerve is a finite power of $\iota$ in every multidegree (\lk{definition.2.3.10}{Definition\nobreakspace 2.3.10\null }).
Hence there is a unique natural transformation $F\colon S\Rightarrow\const(\Bdeloop{d}M)$ with $\Bdeloop{d}(\iota)\circ F\simeq\rho_mj$.
Evaluating at $s$ and $u$ and cancelling $\iota$, we obtain from Step~1
\[
  F\circ s\simeq\mathrm{gen}\circ\operatorname{lab},
  \qquad
  F\circ u\simeq\mathrm{gen}\circ e_U.
\]
The generator selected by $u$ has multiplicity~$1$ in $s$ and degree~$1$ under $F$, and all other generators have degree~$0$ under $F$.
Therefore \lk{section*.722}{Lemma\nobreakspace 7.2.28\null \nobreakspace\textup{{\textup  {(ii)}}\null }} yields $\operatorname{lab}\simeq e_U$.

\emph{Step~4: the natural transformation $\widetilde\Psi_{\mathrm{neck}}$.}
By Step~1, the cell $qu\colon\const(c_d)\Rightarrow S_{z_\epsilon}$ comes with the path
\[
  hqu\;\simeq\;r_mju\;\simeq\;r_m\bigl(\Omega(e_U)\bigr)\;\simeq\;\mathrm{in}_m\gamma_{B,k}(e_U).
\]
By \lk{equation.7.1}{Equation\nobreakspace 7.1\null }, the pair $(e_U,qu)$ with this path is a section over $\cB$ of the functor $\Gen_k(S_{z_\epsilon})$, and Step~3 identifies its label with $\operatorname{lab}$.
By straightening, this section is a natural transformation $\widetilde\Psi_{\mathrm{neck}}\colon\widetilde V|_{\cJ_{(\vec d,1)}^{\op}}\Rightarrow(\beta_\epsilon^{\op})^*\operatorname{SGen}_k$ over $(\beta_\epsilon^{\op})^*V_\bullet\times\const(E)$.

\emph{Step~5: the fibres.}
Fix $\widetilde J\in\cJ_{(\vec d,1)}$ and $z\in V(\operatorname{fgt}(\widetilde J))$, put $y:=z_{\widetilde J}\in V_m$ and $D:=D_z(\widetilde J)$, and let $P\colon D\to\Gen_k(S_y)$ be the induced map over $E$.
Since $\Spa_{/E}\to\Spa$ detects equivalences, it suffices to prove that the underlying map of spaces is an equivalence.

By \lk{lemma.7.2.11}{Lemma\nobreakspace 7.2.11\null }, $\widetilde J$ is one of $e_{t,i}$, $u_{t,j}$, or $\mathrm{jt}_s$, and $(m,i,y)$ is $(m_t,i,z_t)$, $(m_t+1,j+1,(s^j)^*(z_t))$, or $(1,1,(s^0)^*(w_s))$, respectively.
In each case, $\operatorname{sl}_i$ induces an equivalence (\lk{lemma.7.2.22}{Lemma\nobreakspace 7.2.22\null })
\[
  \kappa\colon L:=\int_{e\in E}\Lift_d\bigl(\operatorname{Exp}_m;\gamma_{B,k}(e),y\bigr)\xrightarrow{\ \simeq\ }D.
\]
Since $k<d$, we have $\Gen_k(K^{(m)})\simeq E$ (\lk{section*.575}{Lemma\nobreakspace 6.2.8\null \nobreakspace\textup{{\textup  {(ii)}}\null }}).
Hence \lk{corollary.7.2.6}{Corollary\nobreakspace 7.2.6\null } in dimension~$d$ for $K^{(m)}$ and $y$ gives the composite
\[
  P'\colon L\xrightarrow{\ \simeq\ }
  \Gen_k(S_y)\mathop{\times}_{\Map(c_d,S_y)}\Occ(S_y)
  \longrightarrow\Gen_k(S_y).
\]
By the assumption in dimension~$d$, the fibres of the second map are contractible, so $P'$ is an equivalence.
We prove that $P\kappa\simeq P'$ as maps of spaces.

Let $\eta\colon\Gen_k(S_y)\to\Map(c_d,S_y)$ be the identity-extended generator map (\lk{notation.7.2.5}{Notation\nobreakspace 7.2.5\null }).
The $k$-generator map is an equivalence onto $\Map(c_0,S_y)$ for $k=0$ (\lk{definition.2.1.8}{Definition\nobreakspace 2.1.8\null }) and a monomorphism for $k\geq1$ (\lk{corollary.2.4.22}{Corollary\nobreakspace 2.4.22\null }, \lk{corollary.2.4.1}{Corollary\nobreakspace 2.4.1\null }), and identity extension is a monomorphism (\lk{section*.60}{Proposition\nobreakspace 1.1.28\null \nobreakspace\textup{{\textup  {(i)}}\null }}).
Thus $\eta$ is a monomorphism, and it suffices to prove that $\eta P\kappa\simeq\eta P'$.

Over $L$, let $e$ be the projection to $E$, put $x:=\mathrm{in}_m\gamma_{B,k}(e)$, and let $\hat y\colon c_d\to\operatorname{Exp}_m[x^+]$ be the tautological lift.
Let $c_d\xactto[s']S'\xinertto[g]\operatorname{Exp}_m[x^+]$ be its support, and let $\omega\in\Gen_d(S')$ be the generator over $x^+$.
Let $H$ be the family of inert functors (\lk{theorem.2.6.2}{Theorem\nobreakspace 2.6.2\null })
\[
  H\colon\operatorname{Exp}_m[x^+]\longrightarrow\operatorname{Exp}_m^{\mathrm{one}}\xrightarrow{\ \operatorname{sl}_i\ }\widetilde{\operatorname{Exp}}_m,
  \qquad
  x^+\longmapsto\bar\omega_{e,i}\simeq\Omega(e).
\]
By the definition of $\kappa$, the cell $\hat z_\epsilon$ pulls back to $H\hat y$, and $r_mH$ is the retraction $r_x$ of $\operatorname{Exp}_m[x^+]$ (\lk{lemma.7.2.22}{Lemma\nobreakspace 7.2.22\null }).
Since $H$ is inert, $(s',Hg)$ is the support of $H\hat y$, so $(s,j)$ pulls back to $(s',Hg)$ (\lk{lemma.7.2.2}{Lemma\nobreakspace 7.2.2\null }).
The cell $\gamma(\omega)$ with the path $Hg(\omega)\simeq H(x^+)\simeq\Omega(e)$ is then a section of $\kappa^*U\simeq\const(\ast)$, so $u$ pulls back to $\gamma(\omega)$.

Let $(\xi,\theta)$ be the family of occurrences that \lk{proposition.7.2.3}{Proposition\nobreakspace 7.2.3\null } assigns to $\hat y$.
Its host is $S'$, its hole is $\omega$, and $h_y\theta j_\xi\simeq r_xg\simeq r_mHg$, where $h_y\colon S_y\inertto\operatorname{Exp}_m$ is the support of $y$.
Thus $(\theta j_\xi,h_y)$ is an active--inert factorization of $r_mHg$, and precomposing it with $s'$ gives the support factorization of $y$.
By uniqueness of these factorizations (\lk{lemma.7.2.2}{Lemma\nobreakspace 7.2.2\null }), $q$ pulls back to $\theta j_\xi$.
Writing $x_0$ for the mark of $\ins(\xi)$, we conclude from \lk{section*.636}{Proposition\nobreakspace 7.1.10\null \nobreakspace\textup{{\textup  {(iii)}}\null }} and \lk{definition.7.1.21}{Definition\nobreakspace 7.1.21\null } that
\[
  \eta P\kappa\;\simeq\;\theta j_\xi(\omega)\;\simeq\;\theta v_\xi(x_0)\;=\;\mu_{S_y}(\xi,\theta)\;\simeq\;\eta P'.
\]
\end{proof}

\begin{construction}[The computad of a single-bead cell]
\label{con:mocc-bead-cell-computad}
Assume \lk{hypothesis.7.2.26}{Hypothesis\nobreakspace 7.2.26\null }, and fix $m\geq1$ and $z\in V_m=\Map(c_d,\operatorname{Exp}_m)$ with intrinsic $d$-molecule support $h_z\colon S_z\inertto\operatorname{Exp}_m$ and active factors $a_{\ev_0}\colon S_z\actto S_{0^*(z)}$ and $a_{\ev_m}\colon S_z\actto S_{m^*(z)}$ of $\ev_0\circ h_z$ and $\ev_m\circ h_z$.
\begin{enumerate}[label=\textup{(\arabic*)}]
  \item\ilb{item:mocc-bead-cell-computad-long-edge}
    Let $y_z\in\Map(c_n,C)$ be the image of $z$ under the long-edge map $V_m\to(\Lseg V)_m\to(\Lseg V)_1\simeq\Map(c_n,C)$ (\lk{section*.576}{Lemma\nobreakspace 6.2.8\null \nobreakspace\textup{{\textup  {(iii)}}\null }}, \lk{proposition.2.2.4}{Proposition\nobreakspace 2.2.4\null }).
  \item\ilb{item:mocc-bead-cell-computad-total}
    Let $\operatorname{Aux}_z\subseteq\Gen_d(S_z)$ be the finite discrete set of $d$-generators of $S_z$ mapped by $\Gen_d(h_z)$ into the auxiliary summand $E_{\mathrm{top}}\times\{1,\ldots,m\}\subseteq\Gen_d(\operatorname{Exp}_m)$, and let $K_{S_z}^-$ be the subcomputad of $\Gen(S_z)$ obtained by deleting $\operatorname{Aux}_z$.
    For each $g\in\operatorname{Aux}_z$, let $(\alpha_g,i_g)\in E_{\mathrm{top}}\times\{1,\ldots,m\}$ satisfy $\Gen_d(h_z)(g)=\overline{\alpha_g}_{i_g}$.
    Write $\bar A_g\inertto S_z$ for the $d$-atom support of $g$, $K_g^-:=\Gen(\bar A_g)_{\leq d-1}$ for its boundary, $P_g^-,P_g^+\inertto B$ for the supports of $\mathrm{src}(\alpha_g)$ and $\mathrm{tgt}(\alpha_g)$, and $A_g\inertto C$ for the $n$-atom support of $\alpha_g$.
    Define the computad pushout in $(\Cpd_n)_{/K}$
    \[
      K_{z,\mathrm{tot}}:=K_{S_z}^-\mathop{\amalg}_{\coprod_{g\in\operatorname{Aux}_z}K_g^-}\coprod_{g\in\operatorname{Aux}_z}\Gen(A_g),
    \]
    where $K_g^-\to K_{S_z}^-$ is the restriction of $\bar A_g\inertto S_z$, and $K_g^-\to\Gen(A_g)$ is the support inclusion of the common boundary $\partial c_d\to\partial c_n\to B$ of $g$ and $\alpha_g$ (\lk{construction.6.2.5}{Construction\nobreakspace 6.2.5\null }, \lk{proposition.3.3.4}{Proposition\nobreakspace 3.3.4\null }).
    The map $K_{S_z}^-\to K$ is the restriction $K_{S_z}^-\to K_{\leq d}$ of $\Gen(h_z)$ followed by $K_{\leq d}\to K$.
\end{enumerate}
\end{construction}

\begin{lemma}[Intrinsic support of a single-bead cell]
\label{lem:mocc-bead-cell-support}
Assume \lk{hypothesis.7.2.26}{Hypothesis\nobreakspace 7.2.26\null }, and let $m\geq1$ and $z\in V_m$ with the data of \lk{construction.7.2.30}{Construction\nobreakspace 7.2.30\null }.
\begin{enumerate}[label=\textup{(\roman*)}]
  \item\ilb{item:mocc-bead-cell-support-intrinsic}
    The inert functor $\Free(K_{z,\mathrm{tot}})\to C$ is the intrinsic support $Q_{y_z}\inertto C$ of $y_z$.
  \item\ilb{item:mocc-bead-cell-support-pushout}
    The maps $\Gen_k(a_{\ev_0})$ and $\Gen_k(a_{\ev_m})$, together with the inclusions $S_{0^*(z)},S_{m^*(z)}\inertto Q_{y_z}$ of the supports of the $d$-source and the $d$-target of $y_z$, induce an equivalence in $\Spa_{/E}$,
    \[
      \Gen_k(S_{0^*(z)})\mathop{\amalg}_{\Gen_k(S_z)}\Gen_k(S_{m^*(z)})\xrightarrow{\ \simeq\ }\Gen_k(Q_{y_z}).
    \]
\end{enumerate}
\end{lemma}
\begin{proof}[prf:mocc-bead-cell-support]
\emph{Step~1: reduction to $m=1$.}
Let $\theta_m\colon[1]\to[m]$ ($0\mapsto0$, $1\mapsto m$) be the unique active map.
By \lk{construction.6.2.5}{Construction\nobreakspace 6.2.5\null }, $\theta_m^*\colon\operatorname{Exp}_m\to\operatorname{Exp}_1$ fixes $B$ and, for every $\alpha\in E_{\mathrm{top}}$ and every $1\leq i\leq m$, maps $\bar\alpha_i$ to $\bar\alpha_1$; hence $\theta_m^*$ realizes a computad map in all dimensions at most~$d$ and is inert (\lk{theorem.2.6.2}{Theorem\nobreakspace 2.6.2\null }).
Set $z':=\theta_m^*(z)\in V_1=\Map(c_d,\operatorname{Exp}_1)$.
By simplicial naturality of $\eta_V\colon V\to\Lseg V$, we have $y_{z'}\simeq y_z$, $0^*(z')=0^*(z)$, and $1^*(z')=m^*(z)$; by inertness of $\theta_m^*$ (\lk{section*.102}{Lemma\nobreakspace 1.3.5\null \nobreakspace\textup{{\textup  {(ii)}}\null }}), $S_{z'}\simeq S_z$ with support inclusion $\theta_m^*\circ h_z\colon S_z\inertto\operatorname{Exp}_1$.

\emph{Step~2: $\widetilde y_z$ is active, hence $\Free(K_{z,\mathrm{tot}})\simeq Q_{y_z}$.}
Let $h\colon K_{z,\mathrm{tot}}\to K$ be the structure computad map realizing the inert functor $\Free(h)\colon\Free(K_{z,\mathrm{tot}})\inertto C$ (\lk{theorem.2.6.2}{Theorem\nobreakspace 2.6.2\null }).
The $n$-generators of $K_{z,\mathrm{tot}}$ are indexed by $\operatorname{Aux}_z$, with $g$ corresponding to the unique $n$-generator $a_g$ of $A_g$.
Let $\bar g_1:=\bar\gamma_{1,1}(a_g)$ be the auxiliary $d$-generator of $a_g$ in the expanded $d$-computad $(K_{z,\mathrm{tot}})^{(1)}$ (\lk{construction.6.2.5}{Construction\nobreakspace 6.2.5\null }).
Its boundary is the common boundary of the two $d$-faces of $a_g$, which is carried by $K_g^-$.
Hence mapping $K_{S_z}^-$ into $(K_{z,\mathrm{tot}})_{\leq d}\hookrightarrow(K_{z,\mathrm{tot}})^{(1)}$ and the top $d$-generator of each $\bar A_g$ to $\bar g_1$ defines a computad map $\psi_z\colon\Gen(S_z)\to(K_{z,\mathrm{tot}})^{(1)}$ over $K^{(1)}$.
Let $V(K_{z,\mathrm{tot}})$ be the partial last row of $\Free(K_{z,\mathrm{tot}})$ (\lk{lemma.6.2.8}{Lemma\nobreakspace 6.2.8\null }), put $\widetilde z':=(\Free\psi_z)(q_{S_z})\in V(K_{z,\mathrm{tot}})_1$, and let $\widetilde y_z\in\Map(c_n,\Free(K_{z,\mathrm{tot}}))$ be the image of $\widetilde z'$ under $\eta_1\colon V(K_{z,\mathrm{tot}})_1\to\Map(c_n,\Free(K_{z,\mathrm{tot}}))$.
By functoriality of \lk{lemma.6.2.8}{Lemma\nobreakspace 6.2.8\null } along $h\colon K_{z,\mathrm{tot}}\to K$, we have $(\Free h)(\widetilde y_z)\simeq y_{z'}\simeq y_z$.

The constructions of $\operatorname{Aux}_z$, $K_{z,\mathrm{tot}}$, $\psi_z$, and $\widetilde y_z$ depend only on the $d$-molecule $(S_z,q_{S_z})$ and the inert functor $\theta_m^*h_z\colon S_z\inertto\operatorname{Exp}_1$.
They therefore apply to every pair consisting of a $d$-molecule $(S,q_S)$ and an inert functor $h_S\colon S\inertto\operatorname{Exp}_1$ to yield $\operatorname{Aux}_S$, $K_{S,\mathrm{tot}}$, $\psi_S$, and $\widetilde y_S$, invariantly under equivalence of such pairs.
Let $\mathcal M\subseteq\Mol_d$ be the replete full subcategory of those $(S,q_S)$ such that for every inert functor $h_S\colon S\inertto\operatorname{Exp}_1$, the cell $\widetilde y_S\colon c_n\to\Free(K_{S,\mathrm{tot}})$ is active.
We prove $\mathcal M=\Mol_d$ by inductive generation (\lk{theorem.3.3.7}{Theorem\nobreakspace 3.3.7\null }), verifying that $\mathcal M$ contains identity molecules and $d$-atoms and is closed under binary composites $\circ_i$ ($0\leq i<d$):
\begin{enumerate}[label=\textup{(\alph*)}]
  \item Suppose that $\operatorname{Aux}_S=\varnothing$.
  This covers the identity molecules $S=\walkingid^*R$ with $R\in\Mol_{d-1}$, and the $d$-atoms whose $d$-generator is not in $\operatorname{Aux}_S$.
  Then $K_{S,\mathrm{tot}}=\Gen(S)$ has no $n$-generators, so its expansion is constant (\lk{construction.6.2.5}{Construction\nobreakspace 6.2.5\null }), and $\widetilde y_S$ is the image of a degenerate edge at $q_S$.
  Since the unit $V(K_{S,\mathrm{tot}})\to\Lseg V(K_{S,\mathrm{tot}})$ is simplicial, $\widetilde y_S=\walkingid^*q_S$, which is active (\lk{section*.278}{Theorem\nobreakspace 3.2.3\null \nobreakspace\textup{{\textup  {(iv)}}\null }}).
  \item Let $S$ be a $d$-atom with $d$-generator $g\in\operatorname{Aux}_S$.
  Then $K_{S,\mathrm{tot}}=\Gen(A_g)$ and $\widetilde y_S=\eta_1(\bar g_1)$.
  By part~(1) of \lk{section*.180}{Theorem\nobreakspace 2.4.13\null \nobreakspace\textup{{\textup  {(c)}}\null }}, this cell is $\gamma(a_g)$, the active mark of the $n$-atom $A_g$ (\lk{proposition.3.3.4}{Proposition\nobreakspace 3.3.4\null }).
  \item Let $0\leq i<d$, let $S=S_2\circ_i S_1$ along $(R,r)\in\Mol_i$ with $S_1,S_2\in\mathcal M$, and let $h_S\colon S\inertto\operatorname{Exp}_1$ be inert.
  Because the pushout legs $S_1,S_2\inertto S$ are inert (\lk{section*.277}{Theorem\nobreakspace 3.2.3\null \nobreakspace\textup{{\textup  {(iii)}}\null }}), the restrictions $h_{S_1}$ and $h_{S_2}$ are inert, so $\widetilde y_{S_1}$ and $\widetilde y_{S_2}$ are active and for $j\in\{1,2\}$ we have $(\Free(K_{S_j,\mathrm{tot}}),\widetilde y_{S_j})\in\Mol_n$.
  Since $\Gen_d(R)=\varnothing$, the set $\operatorname{Aux}_S$ splits as $\operatorname{Aux}_{S_1}\amalg\operatorname{Aux}_{S_2}$, so $K_{S,\mathrm{tot}}\simeq K_{S_1,\mathrm{tot}}\amalg_{\Gen(R)}K_{S_2,\mathrm{tot}}$ (\lk{section*.277}{Theorem\nobreakspace 3.2.3\null \nobreakspace\textup{{\textup  {(iii)}}\null }}, \lk{lemma.2.1.7}{Lemma\nobreakspace 2.1.7\null }).
  Because $\eta_{-,1}\colon(\Lseg_d\cdots\Lseg_1 N^{\mathrm{pw}}(K_{S,\mathrm{tot}}))_{-,1}\simeq N_d(\Free K_{S,\mathrm{tot}}^{(1)})\to(N_n\Free K_{S,\mathrm{tot}})_{-,1}$ (\lk{section*.574}{Lemma\nobreakspace 6.2.8\null \nobreakspace\textup{{\textup  {(i)}}\null }}) is a morphism of $d$-fold simplicial spaces, it commutes with $i$-source and $i$-target operators ($i<d$), so both the $i$-target of $\widetilde y_{S_1}$ and the $i$-source of $\widetilde y_{S_2}$ in $\Free(K_{S,\mathrm{tot}})$ are $r\colon c_i\actto R\inertto\Free(K_{S,\mathrm{tot}})$.
  Because for $j\in\{1,2\}$ the realizations $\Free(K_{S_j,\mathrm{tot}})\inertto\Free(K_{S,\mathrm{tot}})$ are inert (\lk{theorem.2.6.2}{Theorem\nobreakspace 2.6.2\null }) and supports are preserved by inert postcomposition (\lk{section*.102}{Lemma\nobreakspace 1.3.5\null \nobreakspace\textup{{\textup  {(ii)}}\null }}), uniqueness of supports (\lk{section*.88}{Proposition\nobreakspace 1.2.15\null \nobreakspace\textup{{\textup  {(vi)}}\null }}) yields $\partial_i^+(\Free(K_{S_1,\mathrm{tot}}),\widetilde y_{S_1})\simeq(R,r)\simeq\partial_i^-(\Free(K_{S_2,\mathrm{tot}}),\widetilde y_{S_2})$.
  Since $\Free$ preserves the computad pushout (\lk{lemma.2.1.7}{Lemma\nobreakspace 2.1.7\null }), $\Free(K_{S_2,\mathrm{tot}})\amalg_R\Free(K_{S_1,\mathrm{tot}})\simeq\Free(K_{S,\mathrm{tot}})$, and $\eta_{-,1}$ preserves $\circ_i$; hence $\widetilde y_S\simeq\widetilde y_{S_2}\circ_i\widetilde y_{S_1}$ is the active mark of $\Free(K_{S_2,\mathrm{tot}})\circ_i\Free(K_{S_1,\mathrm{tot}})\in\Mol_n$ (\lk{section*.277}{Theorem\nobreakspace 3.2.3\null \nobreakspace\textup{{\textup  {(iii)}}\null }}).
  Hence $S\in\mathcal M$.
\end{enumerate}
Thus $\mathcal M=\Mol_d$.
Applying this to $S=S_z$ and $h_S=\theta_m^*h_z$ shows that $\widetilde y_z$ is active.
Since $\Free(h)$ is inert and $(\Free h)(\widetilde y_z)\simeq y_z$, uniqueness of supports (\lk{section*.88}{Proposition\nobreakspace 1.2.15\null \nobreakspace\textup{{\textup  {(vi)}}\null }}) yields $\Free(K_{z,\mathrm{tot}})\xrightarrow{\simeq}Q_{y_z}$ over $C$, proving~\lk{section*.727}{\textup{{\textup  {(i)}}\null }}.

\emph{Step~3: the pushout of generators.}
For each $g\in\operatorname{Aux}_z$, the functors $\ev_0,\ev_m\colon\operatorname{Exp}_m\to B$ substitute $P_g^-$ and $P_g^+$, respectively, for $\bar A_g$.
Simultaneous substitution (\lk{section*.640}{Proposition\nobreakspace 7.1.12\null \nobreakspace\textup{{\textup  {(ii)}}\null }}) therefore yields the equivalences over $K_{\leq d}$,
\[
  \Gen(S_{0^*(z)})\;\simeq\;K_{S_z}^-\mathop{\amalg}_{\coprod_{g\in\operatorname{Aux}_z}K_g^-}\coprod_{g\in\operatorname{Aux}_z}\Gen(P_g^-),
  \qquad
  \Gen(S_{m^*(z)})\;\simeq\;K_{S_z}^-\mathop{\amalg}_{\coprod_{g\in\operatorname{Aux}_z}K_g^-}\coprod_{g\in\operatorname{Aux}_z}\Gen(P_g^+).
\]
This identifies $\Gen_k(a_{\ev_0})$ and $\Gen_k(a_{\ev_m})$ with the pushout legs from $\Gen_k(K_{S_z}^-)=\Gen_k(S_z)$.
For each $g\in\operatorname{Aux}_z$, \lk{section*.263}{Lemma\nobreakspace 3.1.12\null \nobreakspace\textup{{\textup  {(iii)}}\null }} and \lk{lemma.2.1.7}{Lemma\nobreakspace 2.1.7\null } give $\Gen_k(A_g)\simeq\Gen_k(P_g^-)\amalg_{\Gen_k(K_g^-)}\Gen_k(P_g^+)$ ($k<d$).
Applying $\Gen_k$ (\lk{lemma.2.1.7}{Lemma\nobreakspace 2.1.7\null }) therefore yields the pushout equivalence in $\Spa_{/E}$,
\[
  \Gen_k(S_{0^*(z)})\mathop{\amalg}_{\Gen_k(S_z)}\Gen_k(S_{m^*(z)})\xrightarrow{\ \simeq\ }\Gen_k(K_{z,\mathrm{tot}})\;\simeq\;\Gen_k(Q_{y_z}).
\]
Its legs come from the inert functors $S_{0^*(z)},S_{m^*(z)}\inertto\Free(K_{z,\mathrm{tot}})$ that fix $\Free K_{S_z}^-$ and restrict to the inclusions $P_g^\pm\inertto A_g$.

It remains to identify these functors with the support inclusions of the two $d$-faces of $\widetilde y_z$.
The functor $\ev_0\circ\Free\psi_z\colon S_z\to\Free(K_{z,\mathrm{tot}})$ fixes $\Free K_{S_z}^-$ and sends each $g\in\operatorname{Aux}_z$ to the $d$-source of $a_g$, so it is $a_{\ev_0}$ followed by $S_{0^*(z)}\inertto\Free(K_{z,\mathrm{tot}})$.
It sends $q_{S_z}$ to the $d$-source of $\widetilde y_z$, because the unit $V(K_{z,\mathrm{tot}})\to\Lseg V(K_{z,\mathrm{tot}})$ is simplicial.
By uniqueness of supports, $S_{0^*(z)}\inertto\Free(K_{z,\mathrm{tot}})$ is the support inclusion of this $d$-source.
The same argument with $\ev_1$ treats the $d$-target, which proves~\lk{section*.728}{\textup{{\textup  {(ii)}}\null }}.
\end{proof}

\begin{notation}[Support generators on simplices and intervals]
\label{not:mocc-support-intervals}
Assume \lk{hypothesis.7.2.26}{Hypothesis\nobreakspace 7.2.26\null }, and let $m\geq0$ and $z\in V_m$.
Restricting the functor of \lk{lemma.7.2.27}{Lemma\nobreakspace 7.2.27\null } to the simplices of $z$ gives the functor
\[
  G_z\colon(\Delta_{/[m]})^{\op}\longrightarrow\Spa_{/E},
  \qquad
  \bigl(\theta\colon[r]\to[m]\bigr)\longmapsto\Gen_k(S_{\theta^*(z)}).
\]
Let $\operatorname{Int}_m$ be the poset of nonempty subintervals $[a,c]\subseteq[m]$, ordered by inclusion.
Let $\iota\colon\operatorname{Int}_m\hookrightarrow\Delta_{/[m]}$ send $[a,c]$ to the inert map $\iota_{[a,c]}\colon[c-a]\inertto[m]$ with image $[a,c]$, and let $\mathrm{end}\colon\Delta_{/[m]}\to\operatorname{Int}_m$ send $\theta\colon[r]\to[m]$ to $[\theta(0),\theta(r)]$.
For $I\in\operatorname{Int}_m$, write $G_z(I):=G_z(\iota_I)$.
\end{notation}

\begin{lemma}[Support generators on intervals]
\label{lem:mocc-interval-support-generators}
Let $m$, $z$, $G_z$, $\iota$, and $\mathrm{end}$ be as in \lk{notation.7.2.32}{Notation\nobreakspace 7.2.32\null }.
\begin{enumerate}[label=\textup{(\roman*)}]
  \item\ilb{item:mocc-interval-support-generators-reduction}
    The morphisms $\theta\to\iota_{\mathrm{end}(\theta)}$ in $\Delta_{/[m]}$ induce an equivalence
    \begin{equation}\label{eq:mocc-interval-factorization}
      G_z\;\simeq\;(\mathrm{end}^{\op})^*(G_z\circ\iota^{\op})
      \qquad\text{in }\Fun\bigl((\Delta_{/[m]})^{\op},\Spa_{/E}\bigr).
    \end{equation}
  \item\ilb{item:mocc-interval-support-generators-pushout}
    For every $0<p<m$, the square
    \[
      \dg{88}{137.70895pt}{29.03859pt}{29.03859pt}
    \]
    is a pushout in $\Spa_{/E}$.
\end{enumerate}
\end{lemma}
\begin{proof}[prf:mocc-interval-support-generators]
\emph{Assertion~\lk{section*.730}{\textup{{\textup  {(i)}}\null }}.}
By active--inert factorization in $\Delta$ (\lk{proposition.1.3.9}{Proposition\nobreakspace 1.3.9\null }), every $\theta\colon[r]\to[m]$ factors uniquely as an active map $\bar\theta\colon[r]\actto[c-a]$ followed by $\iota_{[a,c]}$ with $[a,c]=\mathrm{end}(\theta)$, and it factors through $\iota_{[a',c']}$ if and only if $\mathrm{end}(\theta)\subseteq[a',c']$.
Hence $\mathrm{end}$ is left adjoint to $\iota$, and the unit at $\theta$ is $\bar\theta\colon\theta\to\iota_{\mathrm{end}(\theta)}$.
The active map $\bar\theta$ induces an inert functor $\bar\theta^*\colon\operatorname{Exp}_{c-a}\inertto\operatorname{Exp}_r$ (\lk{construction.6.2.5}{Construction\nobreakspace 6.2.5\null }, \lk{theorem.2.6.2}{Theorem\nobreakspace 2.6.2\null }), so $G_z$ sends the unit to an equivalence (\lk{section*.102}{Lemma\nobreakspace 1.3.5\null \nobreakspace\textup{{\textup  {(ii)}}\null }}).

\emph{Assertion~\lk{section*.731}{\textup{{\textup  {(ii)}}\null }}.}
With the data of \lk{construction.7.2.30}{Construction\nobreakspace 7.2.30\null }, put $S:=S_z$, $S^-:=\Free(K_{S_z}^-)$, and $T_g:=\Free(K_g^-)$ for $g\in\operatorname{Aux}_z$.
Restoring the deleted generators gives the pushout (\lk{construction.7.1.7}{Construction\nobreakspace 7.1.7\null }, \lk{lemma.2.1.7}{Lemma\nobreakspace 2.1.7\null })
\[
  S\;\simeq\;S^-\mathop{\amalg}_{\coprod_{g\in\operatorname{Aux}_z}T_g}\coprod_{g\in\operatorname{Aux}_z}\bar A_g.
\]
Let $T$ be one of the categories $S$, $S^-$, $T_g$, and $\bar A_g$, let $I=[a,c]\in\operatorname{Int}_m$, and let
\[
  T\actto X_I(T)\inertto\operatorname{Exp}_{c-a}
\]
be the active--inert factorization of the composite $T\to S\xinertto[h_z]\operatorname{Exp}_m\xrightarrow{\iota_I^*}\operatorname{Exp}_{c-a}$.
These factorizations are functorial in $T$ and $I$ (\lk{lemma.7.2.2}{Lemma\nobreakspace 7.2.2\null }), and $X_I(S)\simeq S_{\iota_I^*(z)}$ (\lk{section*.101}{Lemma\nobreakspace 1.3.5\null \nobreakspace\textup{{\textup  {(i)}}\null }}).
Below dimension $d$, each $\iota_I^*$ is the identity of $\Free(K_{\leq d-1})$ (\lk{section*.575}{Lemma\nobreakspace 6.2.8\null \nobreakspace\textup{{\textup  {(ii)}}\null }}), so $X_I(T)_{\leq d-1}$ is inert over $\Free(K_{\leq d-1})$ (\lk{section*.93}{Lemma\nobreakspace 1.2.17\null \nobreakspace\textup{{\textup  {(i)}}\null }}).
Since $k<d$, the space $\Gen_k(X_I(T))$ over $E$ is therefore functorial in $T$ and $I$ (\lk{corollary.2.6.12}{Corollary\nobreakspace 2.6.12\null }).
By \lk{lemma.3.1.12}{Lemma\nobreakspace 3.1.12\null } and \lk{lemma.2.1.7}{Lemma\nobreakspace 2.1.7\null }, we obtain the equivalence
\[
  G_z(I)\;\simeq\;\Gen_k\bigl(X_I(S^-)\bigr)\mathop{\amalg}_{\coprod_{g}\Gen_k(X_I(T_g))}\coprod_{g}\Gen_k\bigl(X_I(\bar A_g)\bigr),
\]
naturally in $I\in\operatorname{Int}_m^{\op}$.
Pushouts commute with colimits, so it suffices to prove that $I\mapsto\Gen_k(X_I(T))$ sends the square of the intervals $[0,m]$, $[0,p]$, $[p,m]$, and $[p,p]$ to a pushout for $T=S^-$, $T=T_g$, and $T=\bar A_g$.

The functors $S^-\to\operatorname{Exp}_m$ and $T_g\to\operatorname{Exp}_m$ factor through inert functors to $B$, and every $\iota_I^*$ fixes $B$.
Hence $I\mapsto X_I(S^-)$ and $I\mapsto X_I(T_g)$ are constant.

Let $g\in\operatorname{Aux}_z$, and let $\overline{\alpha_g}_i$ with $i:=i_g$ be its image in $\operatorname{Exp}_m$.
By \lk{construction.6.2.5}{Construction\nobreakspace 6.2.5\null }, the functor $\iota_{[a,c]}^*$ sends $\overline{\alpha_g}_i$ to
\begin{enumerate}[label=\textup{(\alph*)}]
  \item the cell $\mathrm{tgt}(\alpha_g)$ of $B$ if $i\leq a$;
  \item the generator $\overline{\alpha_g}_{i-a}$ if $a<i\leq c$;
  \item the cell $\mathrm{src}(\alpha_g)$ of $B$ if $c<i$.
\end{enumerate}
In case~\textup{(b)}, the functor $\bar A_g\to\operatorname{Exp}_{c-a}$ realizes a computad map, so it is inert (\lk{theorem.2.6.2}{Theorem\nobreakspace 2.6.2\null }) and $X_I(\bar A_g)\simeq\bar A_g$.
In the other cases, $X_I(\bar A_g)$ is the support of $\bar A_g\to B$.
Hence an inclusion $I'\subseteq I$ of two intervals in the same case induces an equivalence $X_I(\bar A_g)\xrightarrow{\simeq}X_{I'}(\bar A_g)$.
If $i\leq p$, then $[0,m]$ and $[0,p]$ are in case~\textup{(b)}, and $[p,m]$ and $[p,p]$ are in case~\textup{(a)}.
If $i>p$, then $[0,m]$ and $[p,m]$ are in case~\textup{(b)}, and $[0,p]$ and $[p,p]$ are in case~\textup{(c)}.
In both cases, two opposite sides of the square are equivalences, so the square is a pushout.
\end{proof}

\begin{proposition}[Inductive step for lower-dimensional generators]
\label{prop:mocc-lower-occurrences}
Let $n\geq2$, fix $0\leq k<n-1$, and assume that for every $(n-1)$-molecule $Q\in\Mol_{n-1}$ and every $e'\in\Gen_k(Q)$, $\fib_{(\walkingid^{n-1-k})^*\gamma(e')}(\mu_Q)\simeq\ast$.
Then for every $(Y,q)\in\Mol_n$ and every $e\in\Gen_k(Y)$,
\[
  \fib_{(\walkingid^{n-k})^*\gamma(e)}(\mu_Y)\;\simeq\;\ast.
\]
\end{proposition}
\begin{proof}[prf:mocc-lower-occurrences]
Apply \lk{hypothesis.7.2.26}{Hypothesis\nobreakspace 7.2.26\null } to $K:=\Gen(Y)$; then $B=Y_{\leq d}$, $C=Y$, and $E=\Gen_k(Y)\simeq\Gen_k(B)$, with $\widetilde Y:=Y[(\omega_e)_{e\in E}]$ and retraction $r_\omega\colon\widetilde Y\to Y$ (\lk{construction.7.2.19}{Construction\nobreakspace 7.2.19\null }).

\emph{Step~1: it suffices to show that $\operatorname{lab}_{\mathrm{tot}}$ is an equivalence on $\fib_q((r_\omega)_*)$.}
By \lk{lemma.7.2.7}{Lemma\nobreakspace 7.2.7\null } in dimension~$n$, \lk{section*.711}{Construction\nobreakspace 7.2.19\null \nobreakspace\textup{{\textup  {(4)}}\null }}, and \lk{lemma.7.2.21}{Lemma\nobreakspace 7.2.21\null }, the homotopy fibre over $e\in E$ of the label map
\[
  \operatorname{lab}_{\mathrm{tot}}\colon\fib_q\bigl((r_\omega)_*\colon\Map(c_n,\widetilde Y)_{\deg_\epsilon=1}\longrightarrow\Map(c_n,Y)\bigr)\longrightarrow E
\]
is $\Lift_n(Y;(\walkingid^{n-k})^*\gamma(e),q)$, which identifies with $\fib_{(\walkingid^{n-k})^*\gamma(e)}(\mu_Y)$ by \lk{corollary.7.2.4}{Corollary\nobreakspace 7.2.4\null }.
It therefore suffices to show that $\operatorname{lab}_{\mathrm{tot}}\colon\fib_q((r_\omega)_*)\to E$ is an equivalence.

\emph{Step~2: the case $E_{\mathrm{top}}=\varnothing$.}
If $E_{\mathrm{top}}=\varnothing$, then $(Y,q)\simeq\walkingid^*(Q,q_0)$ for a $d$-molecule $(Q,q_0)\in\Mol_d$ (\lk{proposition.3.2.5}{Proposition\nobreakspace 3.2.5\null }).
By \lk{lemma.7.2.24}{Lemma\nobreakspace 7.2.24\null }, \lk{corollary.7.2.6}{Corollary\nobreakspace 7.2.6\null } in dimension~$d$, and the dimension-$d$ hypothesis, we obtain the equivalences over $E$:
\[
  \fib_q\bigl((r_\omega)_*\bigr)\;\simeq\;\int_{e\in E}\Lift_d\bigl(Q;\gamma_{B,k}(e),q_0\bigr)\;\xrightarrow{\ \simeq\ }\;\Gen_k(Q)\;=\;E.
\]
Assume henceforth that $E_{\mathrm{top}}\neq\varnothing$ and set $\vec 1:=(1,\ldots,1)\in\N^{E_{\mathrm{top}}}\setminus\{0\}$ (\lk{lemma.3.4.3}{Lemma\nobreakspace 3.4.3\null }).

\emph{Step~3: evaluation of $F_J(z)$ in $\Spa_{/E}$.}
Fix $J\in\cJ_{\vec 1}$ with $b$ beads and $z=(z_1,\ldots,z_b;w_0,\ldots,w_b)\in V(J)$, and write $y_z:=\kappa_J(z)\in(\Lseg V)_{1,\vec 1}\subseteq\Map(c_n,Y)$ for its image under the colimit cocone $\kappa_J\colon V(J)\to(\Lseg V)_{1,\vec 1}$.
For every $0\leq s\leq b$, on $\mathrm{jt}_s$ we have $z_{\mathrm{jt}_s}=(s^0)^*(w_s)$ and $S_{(s^0)^*(w_s)}\simeq S_{w_s}$ since $(s^0)^*\colon B\inertto\operatorname{Exp}_1$ is inert; for every $1\leq t\leq b$ and every $1\leq i\leq m_t$, on $e_{t,i}$ we have $z_{e_{t,i}}=z_t$; and for every $1\leq t\leq b$ and every $0\leq j\leq m_t$, on $u_{t,j}$ we have $z_{u_{t,j}}=(s^j)^*(z_t)$ and $S_{(s^j)^*(z_t)}\simeq S_{z_t}$ since $(s^j)^*\colon\operatorname{Exp}_{m_t}\inertto\operatorname{Exp}_{m_t+1}$ is inert.
By \lk{proposition.7.2.23}{Proposition\nobreakspace 7.2.23\null } and \lk{lemma.7.2.29}{Lemma\nobreakspace 7.2.29\null }, $\overline D_z$ on $\Lambda_b$ identifies in $\Spa_{/E}$ with the zigzag
\[
  \Gen_k(S_{w_0})\xleftarrow{\ \Gen_k(a_{\ev_0})\ }\Gen_k(S_{z_1})\xrightarrow{\ \Gen_k(a_{\ev_{m_1}})\ }\Gen_k(S_{w_1})\longleftarrow\cdots\xrightarrow{\ \Gen_k(a_{\ev_{m_b}})\ }\Gen_k(S_{w_b}).
\]
By \lk{section*.728}{Lemma\nobreakspace 7.2.31\null \nobreakspace\textup{{\textup  {(ii)}}\null }}, for each $1\leq t\leq b$ the $t$-th pushout $\Gen_k(S_{w_{t-1}})\amalg_{\Gen_k(S_{z_t})}\Gen_k(S_{w_t})$ identifies with $\Gen_k(Q_{y_{z_t}})$ in $\Spa_{/E}$, and its legs are induced by the supports of the $d$-source and the $d$-target of $y_{z_t}$.
We have $y_z\simeq y_{z_b}\circ_d\cdots\circ_d y_{z_1}$ along $w_1,\ldots,w_{b-1}$ (\lk{proposition.2.2.4}{Proposition\nobreakspace 2.2.4\null }), and each $S_{w_s}$ is also the support of $w_s$ in $Y$, because $B\to Y$ is inert (\lk{section*.102}{Lemma\nobreakspace 1.3.5\null \nobreakspace\textup{{\textup  {(ii)}}\null }}).
Iterating support gluing along these legs (\lk{section*.262}{Lemma\nobreakspace 3.1.12\null \nobreakspace\textup{{\textup  {(ii)}}\null }}) and applying $\Gen_k$ (\lk{lemma.2.1.7}{Lemma\nobreakspace 2.1.7\null }) therefore yields the equivalence in $\Spa_{/E}$
\[
  F_J(z)\;\simeq\;\colim_{\Lambda_b}\overline D_z\;\simeq\;\Gen_k(Q_{y_{z_1}})\mathop{\amalg}_{\Gen_k(S_{w_1})}\cdots\mathop{\amalg}_{\Gen_k(S_{w_{b-1}})}\Gen_k(Q_{y_{z_b}})\;\xrightarrow{\ \simeq\ }\;\Gen_k(Q_{y_z}).
\]

\emph{Step~4: cartesianity of $\widehat r_{\mathrm{row},!}$ on morphisms of $\cJ_{\vec 1}$.}
We show that for every morphism $f\colon J\to J'$ in $\cJ_{\vec 1}$ and every $z'\in V(J')$ with $z:=f^*(z')\in V(J)$, the fibre map $F(f^{\op},z')\colon F_{J'}(z')\to F_J(z)$ is an equivalence.
By \lk{section*.570}{Lemma\nobreakspace 6.2.2\null \nobreakspace\textup{{\textup  {(ii)}}\null }} and horizontal pasting of pullbacks, it suffices to treat elementary inner cofaces and elementary bead merges.
Let $\cQ\subseteq(\operatorname{fgt}^{\op})_{/J}$ be the full subposet spanned by the objects of $(\operatorname{fgt}^{-1}(J'))^{\op}$, which lie over $J$ through $f^{\op}$, and the objects of $(\operatorname{fgt}^{-1}(J))^{\op}$, which lie over $J$ through $\id_J$.
The functor $\operatorname{fgt}^{\op}$ maps $\cQ$ to the single arrow $(J'\to J)$ in $\cJ_{\vec 1}^{\op}$.
The point $z'\in V(J')$ defines a section $\const(\ast)\to V|_{(J'\to J)}$ whose pullback along $\operatorname{fgt}^{\op}|_{\cQ}$ and $\widehat r_{\mathrm{row}}|_{\cQ}$ yields a functor $H\colon\cQ\to\Spa_{/E}$ restricting to $D_{z'}$ on $(\operatorname{fgt}^{-1}(J'))^{\op}$ and to $D_z$ on $(\operatorname{fgt}^{-1}(J))^{\op}$.
Every slice of $(\operatorname{fgt}^{-1}(J))^{\op}\hookrightarrow\cQ$ is either $(\operatorname{fgt}^{-1}(J)_{\leq\widetilde J})^{\op}$ for some $\widetilde J\in\operatorname{fgt}^{-1}(J)$ (initial object $\widetilde J$) or $\operatorname{Sl}(J,\widetilde J')^{\op}$ for some $\widetilde J'\in\operatorname{fgt}^{-1}(J')$ (weakly contractible by \lk{lemma.7.2.12}{Lemma\nobreakspace 7.2.12\null }), so $(\operatorname{fgt}^{-1}(J))^{\op}\hookrightarrow\cQ$ is cofinal (\lk{section*.3052}{Proposition\nobreakspace A.1.3\null \nobreakspace\textup{{\textup  {(i)}}\null }}) and $F(f^{\op},z')$ identifies with the composite
\[
  \colim_{(\operatorname{fgt}^{-1}(J'))^{\op}}H\longrightarrow\colim_{\cQ}H\;\xleftarrow{\ \simeq\ }\;\colim_{(\operatorname{fgt}^{-1}(J))^{\op}}H.
\]

We now compute $H$ from the simplices of $z'$.
For $\widetilde J\in\cQ$, consider the contraction $\pi_*(\widetilde J)\to\operatorname{fgt}(\widetilde J)$ of \lk{construction.7.2.9}{Construction\nobreakspace 7.2.9\null }, followed by $f$ if $\operatorname{fgt}(\widetilde J)=J$.
Let $z'_0\in V_m$ be the component of $z'$ on a bead $\Delta^m$ of $J'$, and let $\cQ_0\subseteq\cQ$ be a full subposet such that for every $\widetilde J\in\cQ_0$ this map sends the $\epsilon$-bead of $\widetilde J$ into $\Delta^m$.
Because the contractions are natural in $\widetilde J$, the restrictions to the $\epsilon$-beads define a functor $\Theta\colon\cQ_0\to(\Delta_{/[m]})^{\op}$, and the cell that \lk{lemma.7.2.29}{Lemma\nobreakspace 7.2.29\null } assigns to $\widetilde J$ is $\Theta(\widetilde J)^*(z'_0)$.
Hence the natural transformation $\widetilde\Psi_{\mathrm{neck}}$ of that lemma and \lk{section*.730}{Lemma\nobreakspace 7.2.33\null \nobreakspace\textup{{\textup  {(i)}}\null }} give the equivalences
\begin{equation}\label{eq:mocc-fibre-diagram-intervals}
  H|_{\cQ_0}\;\simeq\;G_{z'_0}\circ\Theta\;\simeq\;(G_{z'_0}\circ\iota^{\op})\circ(\mathrm{end}^{\op}\circ\Theta)
  \qquad\text{in }\Fun(\cQ_0,\Spa_{/E}).
\end{equation}

\emph{Step~4a: elementary inner cofaces induce equivalences on $F_J(z)$.}
Suppose $f\colon J\to J'$ is an elementary inner coface, so $J$ and $J'$ have the same number of beads $b$ and $f$ acts as an inner coface $d^i\colon[m_t]\hookrightarrow[m_t+1]$ ($1\leq i\leq m_t$) on a single bead~$t$ and as the identity on all other beads.
Split $\cQ$ along the wedge-joint arrows $(\mathrm{jt}'_s\to\mathrm{jt}_s)$ ($0\leq s\leq b$).
On every bead $t'\neq t$, the diagram $H$ is constant across $(\operatorname{fgt}^{-1}(J'))^{\op}\to(\operatorname{fgt}^{-1}(J))^{\op}$.
By \lk{proposition.A.1.7}{Proposition\nobreakspace A.1.7\null }, it suffices to treat the full subposet $\cQ_t=M'_t\cup M_t$, where $M'_t=\{\mathrm{jt}'_{t-1}\}\cup q_{J'}^{-1}(\mathrm{bd}'_t)\cup\{\mathrm{jt}'_t\}$ and $M_t=\{\mathrm{jt}_{t-1}\}\cup q_J^{-1}(\mathrm{bd}_t)\cup\{\mathrm{jt}_t\}$.
We apply \lk{equation.7.3}{Equation\nobreakspace 7.3\null } to $\cQ_0=\cQ_t$ and the $t$-th bead of $J'$, on which the component of $z'$ is $z'_t\in V_{m_t+1}$.
Because $d^i(0)=0$ and $d^i(m_t)=m_t+1$, the functor $\mathrm{end}^{\op}\circ\Theta$ sends $q_{J'}^{-1}(\mathrm{bd}'_t)$ and $q_J^{-1}(\mathrm{bd}_t)$ to $[0,m_t+1]$, sends $\mathrm{jt}'_{t-1}$ and $\mathrm{jt}_{t-1}$ to $[0,0]$, and sends $\mathrm{jt}'_t$ and $\mathrm{jt}_t$ to $[m_t+1,m_t+1]$.
Hence $\mathrm{end}^{\op}\circ\Theta$ factors through $\cQ_t\xrightarrow{q_{\cQ_t}}[1]^{\op}\times\Lambda_1\xrightarrow{\pr_2}\Lambda_1$, and we obtain $H|_{\cQ_t}\simeq q_{\cQ_t}^*(\pr_2^*\overline K_t)$ in $\Fun(\cQ_t,\Spa_{/E})$, where $\overline K_t$ is $\Gen_k(S_{w_{t-1}})\leftarrow\Gen_k(S_{z'_t})\to\Gen_k(S_{w_t})$.
Consider the commutative diagram
\[
  \dg{89}{359.68497pt}{32.07967pt}{32.07967pt}
\]
The outer vertical arrows are equivalences by \lk{proposition.7.2.17}{Proposition\nobreakspace 7.2.17\null }.
For every $(1,x)\in[1]^{\op}\times\Lambda_1$, the comma category $(\{0\}\times\Lambda_1)_{(1,x)/}$ has initial object $(0,x)$, so $\{0\}\times\Lambda_1\hookrightarrow[1]^{\op}\times\Lambda_1$ is cofinal (\lk{section*.3052}{Proposition\nobreakspace A.1.3\null \nobreakspace\textup{{\textup  {(i)}}\null }}) and the bottom-right arrow is an equivalence.
By two-out-of-three on the right square, the middle vertical arrow is an equivalence.
The bottom composite is the identity on $\colim_{\Lambda_1}\overline K_t$, so the top composite is an equivalence.
Hence $F(f^{\op},z')$ is an equivalence.

\emph{Step~4b: elementary bead merges induce equivalences on $F_J(z)$.}
Suppose $f\colon J\to J'$ removes one interior wedge joint $\vec w_s$ ($1\leq s\leq b-1$), merging beads $s$ (length $m_s$) and $s+1$ (length $m_{s+1}$) of $J$ into a single bead $s'$ of length $m:=m_s+m_{s+1}$ in $J'$.
For $j\neq s$, write $\mathrm{jt}'_j$ for the joint of $J'$ at $\vec w_j$, so that it keeps its index in~$J$.
Split $\cQ$ along the two edges $(\mathrm{jt}'_{s-1}\to\mathrm{jt}_{s-1})$ and $(\mathrm{jt}'_{s+1}\to\mathrm{jt}_{s+1})$ into full subposets $\cQ_L$, $\cQ_M=M'\cup M$, and $\cQ_R$, where
\begin{equations*}[rL]
  M' &= \{\mathrm{jt}'_{s-1}\}\cup q_{J'}^{-1}(\mathrm{bd}'_{s'})\cup\{\mathrm{jt}'_{s+1}\},\\
  M &= \{\mathrm{jt}_{s-1}\}\cup q_J^{-1}(\mathrm{bd}_s)\cup\{\mathrm{jt}_s\}\cup q_J^{-1}(\mathrm{bd}_{s+1})\cup\{\mathrm{jt}_{s+1}\}.
\end{equations*}
On $\cQ_L$ and $\cQ_R$, $H$ is constant along $(\operatorname{fgt}^{-1}(J'))^{\op}\to(\operatorname{fgt}^{-1}(J))^{\op}$, so by \lk{proposition.A.1.7}{Proposition\nobreakspace A.1.7\null } it suffices to prove that $\colim_{M'}H\to\colim_{\cQ_M}H\xleftarrow{\simeq}\colim_M H$ is an equivalence.

Let $\overline\cQ_M$ be the $8$-object poset obtained by collapsing $q_{J'}^{-1}(\mathrm{bd}'_{s'})$, $q_J^{-1}(\mathrm{bd}_s)$, and $q_J^{-1}(\mathrm{bd}_{s+1})$ in $\cQ_M$ to $\mathrm{bd}'_{s'}$, $\mathrm{bd}_s$, and $\mathrm{bd}_{s+1}$, with top row $\overline M'=(\mathrm{jt}'_{s-1}\leftarrow\mathrm{bd}'_{s'}\to\mathrm{jt}'_{s+1})$, bottom row $\overline M=(\mathrm{jt}_{s-1}\leftarrow\mathrm{bd}_s\to\mathrm{jt}_s\leftarrow\mathrm{bd}_{s+1}\to\mathrm{jt}_{s+1})$, and vertical relations $\mathrm{jt}'_{s-1}\to\mathrm{jt}_{s-1}$, $\mathrm{jt}'_{s+1}\to\mathrm{jt}_{s+1}$, and $\mathrm{bd}'_{s'}\to\mathrm{bd}_s,\mathrm{jt}_s,\mathrm{bd}_{s+1}$.
We apply \lk{equation.7.3}{Equation\nobreakspace 7.3\null } to $\cQ_0=\cQ_M$ and the merged bead, and write $z'_{s'}\in V_m$ for the component of $z'$ on it.
Since $f$ includes the beads $s$ and $s+1$ as the intervals $[0,m_s]$ and $[m_s,m]$, the functor $\mathrm{end}^{\op}\circ\Theta$ factors as $\cQ_M\xrightarrow{q_{\cQ_M}}\overline\cQ_M\xrightarrow{\lambda}\operatorname{Int}_m^{\op}$, where $\lambda$ sends $\mathrm{bd}'_{s'}\mapsto[0,m]$, $\mathrm{bd}_s\mapsto[0,m_s]$, $\mathrm{bd}_{s+1}\mapsto[m_s,m]$, $\mathrm{jt}'_{s-1},\mathrm{jt}_{s-1}\mapsto[0,0]$, $\mathrm{jt}_s\mapsto[m_s,m_s]$, and $\mathrm{jt}'_{s+1},\mathrm{jt}_{s+1}\mapsto[m,m]$.
Hence $H|_{\cQ_M}\simeq q_{\cQ_M}^*\overline K$ in $\Fun(\cQ_M,\Spa_{/E})$ for $\overline K:=\lambda^*(G_{z'_{s'}}\circ\iota^{\op})\colon\overline\cQ_M\to\Spa_{/E}$.

The inclusion $\overline M\hookrightarrow\overline\cQ_M$ is cofinal (\lk{section*.3052}{Proposition\nobreakspace A.1.3\null \nobreakspace\textup{{\textup  {(i)}}\null }}): the slices at $\mathrm{jt}'_{s-1}$ and $\mathrm{jt}'_{s+1}$ are singletons, and the slice at $\mathrm{bd}'_{s'}$ is the $5$-element linear zigzag $\overline M$.
Applying $q_{\cQ_M}$ yields the commutative diagram
\[
  \dg{90}{292.59741pt}{31.16562pt}{31.16562pt}
\]
The outer vertical arrows are equivalences by \lk{proposition.7.2.17}{Proposition\nobreakspace 7.2.17\null }, and both right horizontal arrows are equivalences by cofinality of $M\hookrightarrow\cQ_M$ (\lk{lemma.7.2.12}{Lemma\nobreakspace 7.2.12\null }) and $\overline M\hookrightarrow\overline\cQ_M$.
By two-out-of-three on the right square, the middle vertical arrow is an equivalence, so $\colim_{M'}H\to\colim_{\cQ_M}H\xleftarrow{\simeq}\colim_M H$ identifies with $\colim_{\overline M'}\overline K\to\colim_{\overline\cQ_M}\overline K\xleftarrow{\simeq}\colim_{\overline M}\overline K$.

It remains to prove that $\colim_{\overline M'}\overline K\to\colim_{\overline\cQ_M}\overline K$ is an equivalence.
We factor $\overline M'\hookrightarrow\overline\cQ_M$ as
\[
  \overline M'\hookrightarrow\overline M'\cup\{\mathrm{jt}_{s-1},\mathrm{jt}_{s+1}\}\hookrightarrow\overline\cQ_M\setminus\{\mathrm{jt}_s\}\hookrightarrow\overline\cQ_M
\]
and show that each inclusion induces an equivalence on the colimits of $\overline K$.
\begin{enumerate}[label=\textup{(\arabic*)}]
  \item The functor $\lambda$ takes the same value at $\mathrm{jt}'_{s\pm1}$ and $\mathrm{jt}_{s\pm1}$, so $\overline K$ sends $\mathrm{jt}'_{s\pm1}\to\mathrm{jt}_{s\pm1}$ to an equivalence.
  Since $\mathrm{jt}'_{s\pm1}$ is terminal among the objects of $\overline M'$ over $\mathrm{jt}_{s\pm1}$, the restriction of $\overline K$ to the second poset is the left Kan extension of its restriction to $\overline M'$ (\cite[{Proposition~7.3.5.1, \href{https://kerodon.net/tag/0300}{Tag\nobreakspace 0300}}]{Lur18}).
  \item The second inclusion is cofinal (\lk{section*.3052}{Proposition\nobreakspace A.1.3\null \nobreakspace\textup{{\textup  {(i)}}\null }}), because without $\mathrm{jt}_s$ the only arrow from $\mathrm{bd}_s$ to an object of the second poset is $\mathrm{bd}_s\to\mathrm{jt}_{s-1}$, and the only one from $\mathrm{bd}_{s+1}$ is $\mathrm{bd}_{s+1}\to\mathrm{jt}_{s+1}$.
  \item The other objects of $\overline\cQ_M$ over $\mathrm{jt}_s$ form the span $\mathrm{bd}_s\leftarrow\mathrm{bd}'_{s'}\to\mathrm{bd}_{s+1}$.
  By \lk{section*.731}{Lemma\nobreakspace 7.2.33\null \nobreakspace\textup{{\textup  {(ii)}}\null }} with $p=m_s$, the space $\overline K(\mathrm{jt}_s)$ is the pushout of $\overline K$ over this span, so $\overline K$ is the left Kan extension of its restriction to $\overline\cQ_M\setminus\{\mathrm{jt}_s\}$ (\cite[{Proposition~7.3.5.1, \href{https://kerodon.net/tag/0300}{Tag\nobreakspace 0300}}]{Lur18}).
\end{enumerate}
Hence $F(f^{\op},z')$ is an equivalence.

\emph{Step~5: descent in $\Spa$ and conclusion.}
By Step~4, $\widehat r_{\mathrm{row},!}\colon\operatorname{fgt}^{\op}_!(\widetilde V|_{\cJ_{(\vec 1,1)}^{\op}})\Rightarrow V|_{\cJ_{\vec 1}^{\op}}$ is a cartesian natural transformation in $\Fun(\cJ_{\vec 1}^{\op},\Spa)$.
By descent in $\Spa$ (\cite[{Theorem~7.7.6.1, \href{https://kerodon.net/tag/05W0}{Tag\nobreakspace 05W0}}]{Lur18}, \cite[{Corollary~7.7.2.23, \href{https://kerodon.net/tag/05U1}{Tag\nobreakspace 05U1}}]{Lur18}), the extension of $\widehat r_{\mathrm{row},!}$ to colimit cocones is cartesian; hence for every $J\in\cJ_{\vec 1}$ the square
\[
  \dg{91}{195.14143pt}{29.58371pt}{29.58371pt}
\]
is cartesian in $\Spa$ (\lk{lemma.7.2.15}{Lemma\nobreakspace 7.2.15\null }).
Its upper arrow lies over $E$ via $\operatorname{lab}_!$ and the restriction of $\operatorname{lab}_{\mathrm{tot}}$ (\lk{proposition.7.2.23}{Proposition\nobreakspace 7.2.23\null }).
By \lk{section*.713}{Lemma\nobreakspace 7.2.20\null \nobreakspace\textup{{\textup  {(ii)}}\null }}, $(r_\omega)_*$ preserves the degree in $\N^{E_{\mathrm{top}}}$, and the right arrow of the square is its restriction to the cells of degree $(\vec 1,1)$.
Since $q$ has degree $\vec 1$ (\lk{lemma.3.4.3}{Lemma\nobreakspace 3.4.3\null }), the fibre of the right arrow over $q$ is $\fib_q((r_\omega)_*)$.
Since $\pi_0\colon\Spa\to\Set$ preserves small colimits, $\coprod_{J\in\cJ_{\vec 1}}V(J)\to(\Lseg V)_{1,\vec 1}$ is surjective on $\pi_0$, so there exist $J\in\cJ_{\vec 1}$ and $z\in V(J)$ with $y_z=\kappa_J(z)\simeq q$.
The support of the active cell $q$ is $Q_q=Y$.
Taking vertical fibres over $z$ in the cartesian square above and applying Step~3 therefore gives equivalences in $\Spa_{/E}$:
\[
  \fib_q\bigl((r_\omega)_*\bigr)\;\xleftarrow{\ \simeq\ }\;F_J(z)\;\xrightarrow{\ \simeq\ }\;\Gen_k(Q_{y_z})\;\simeq\;\Gen_k(Q_q)\;=\;\Gen_k(Y)\;=\;E.
\]
Hence $\operatorname{lab}_{\mathrm{tot}}\colon\fib_q((r_\omega)_*)\to E$ is an equivalence, and Step~1 completes the proof.
\end{proof}

The three cases $k=n$, $k=n-1$, and $k<n-1$ combine by induction on $n$.

\begin{theorem}[Generators occur once]
\label{thm:mocc-occurrences}
For every $n\geq0$, every $(Y,q)\in\Mol_n$, every $0\leq k\leq n$, and every $e\in\Gen_k(Y)$,
\[
  \fib_{(\walkingid^{n-k})^*\gamma(e)}(\mu_Y)\;\simeq\;\ast.
\]
\end{theorem}
\begin{proof}[prf:mocc-occurrences]
We induct on $n\geq0$.
For $n=0$, $\Mol_0^+=\Mol_0\simeq\{\bullet\}$ (\lk{lemma.3.1.18}{Lemma\nobreakspace 3.1.18\null }; \lk{convention.7.1.47}{Convention\nobreakspace 7.1.47\null }) and $\mu_{\{\bullet\}}=\id_\ast$ has contractible fibre.
For $n=1$, \lk{corollary.3.3.21}{Corollary\nobreakspace 3.3.21\null } gives $\Mol_1\simeq\Delta^{\Act}$: every $1$-molecule is $[m]$ ($m\geq0$) with mark $0\to m$, every $1$-atom is $c_1=[1]$ (\lk{definition.3.3.1}{Definition\nobreakspace 3.3.1\null }), and single-hole substitution into $[r]$ at edge $i\to i+1$ substitutes $[k']$ to give $[r-1+k']$ with embedded subinterval $[i,i+k']$.
Hence $\Occ([m])$ is the discrete set of subintervals $[a,b]\subseteq[m]$ and $\mu_{[m]}\colon\Occ([m])\xrightarrow{\simeq}\Map(c_1,[m])$ is an equivalence, so all its fibres are contractible.
Now let $n\geq2$ and assume the claim holds in dimension $n-1$.
For $k=n$, the claim is \lk{proposition.7.1.43}{Proposition\nobreakspace 7.1.43\null }; for $k=n-1$, it is \lk{proposition.7.2.25}{Proposition\nobreakspace 7.2.25\null }; for $0\leq k<n-1$, it is \lk{proposition.7.2.34}{Proposition\nobreakspace 7.2.34\null }.
\end{proof}

\begin{corollary}[Generator lifts identify with support generators]
\label{cor:mocc-generator-lifts-are-support-generators}
For every $n\geq0$, every computad $K\in\Cpd_n$, every $n$-cell $y\colon c_n\to\Free(K)$ with intrinsic support $Q_y\inertto\Free(K)$, and every $0\leq k\leq n$, the map
\[
  \int_{e\in\Gen_k(K)}\Lift_n\bigl(\Free(K);(\walkingid^{n-k})^*\gamma(e),y\bigr)\;\xrightarrow{\ \simeq\ }\;\Gen_k(Q_y)
\]
induced by \lk{corollary.7.2.6}{Corollary\nobreakspace 7.2.6\null } (for $n\geq1$) and path contraction (for $n=0$) is an equivalence over $\Gen_k(K)$.
\end{corollary}
\begin{proof}[prf:mocc-generator-lifts-are-support-generators]
For $n=0$, $K\in\Cpd_0=\Spa$, $\Lift_0(K;e,y)\simeq\operatorname{Path}_K(e,y)$ (\lk{definition.7.2.1}{Definition\nobreakspace 7.2.1\null }), and $\int_{e\in K}\operatorname{Path}_K(e,y)\simeq\ast=\Gen_0(Q_y)$ over $K$.
For $n\geq1$, \lk{corollary.7.2.6}{Corollary\nobreakspace 7.2.6\null } identifies the map with the projection $\Gen_k(Q_y)\times_{\Map(c_n,Q_y)}\Occ(Q_y)\to\Gen_k(Q_y)$, whose fibres are contractible by \lk{theorem.7.2.35}{Theorem\nobreakspace 7.2.35\null }.
\end{proof}

\begin{convention}[Atoms in $\Mol_n^+$]
\label{conv:mocc-atoms-in-plus}
For $n\geq0$, an atom $A\in\Atom_n$ of intrinsic dimension $k\leq n$ is regarded as the object $(A,(\walkingid^{n-k})^*a_A)$ of $\Mol_n^+$, where $a_A\colon c_k\actto A$ is its unique active mark (\lk{definition.3.3.1}{Definition\nobreakspace 3.3.1\null }, \lk{lemma.3.4.5}{Lemma\nobreakspace 3.4.5\null }).
Write $\cA^+\hookrightarrow(\Mol_n^+)^{\Inert}$ for the full subcategory spanned by these identity-extended atoms.
\end{convention}

\begin{proposition}[Inert maps out of atoms are computad maps]
\label{prop:mocc-atomic-inert-maps}
Let $n\geq0$, with $\cA^+\hookrightarrow(\Mol_n^+)^{\Inert}$ as in \lk{convention.7.2.37}{Convention\nobreakspace 7.2.37\null }.
\begin{enumerate}[label=\textup{(\roman*)}]
  \item\ilb{item:mocc-atomic-inert-maps-spaces}
    For every atom $A\in\Atom_n$ and every $Y\in\Mol_n^+$, realization induces a natural equivalence
    \[
      \Map_{(\Mol_n^+)^{\Inert}}(A,Y)\;\xrightarrow{\ \simeq\ }\;\Map_{\Cpd_n}\bigl(\Gen(A),\Gen(Y)\bigr)\;\simeq\;\Gen(Y)(A).
    \]
  \item\ilb{item:mocc-atomic-inert-maps-equivalence}
    The restriction $(\Gen\circ\rho_n^{\Inert})|_{\cA^+}\colon\cA^+\to\Atom_n$ is an equivalence of $\infty$-categories.
\end{enumerate}
\end{proposition}
\begin{proof}[prf:mocc-atomic-inert-maps]
\emph{Assertion~\lk{section*.736}{\textup{{\textup  {(i)}}\null }}.}
For $n=0$, both sides are contractible (\lk{convention.7.1.47}{Convention\nobreakspace 7.1.47\null }).
Let $n\geq1$, let $A\in\Atom_n$ have intrinsic dimension $k\leq n$ and mark $v=(\walkingid^{n-k})^*a_A\colon c_n\actto A$, and let $Y\in\Mol_n^+$.
Let $f\colon A\to Y$ be a morphism in $\Mol_n^+$ with active--inert factorization $f\simeq j\circ a$ ($a\in\Act$, $j\in\Inert$; \lk{theorem.7.1.41}{Theorem\nobreakspace 7.1.41\null }).
Then $\rho_n(f)\simeq\rho_n(j)\circ\rho_n(a)$ is inert if and only if $\rho_n(a)$ is inert (\lk{section*.86}{Proposition\nobreakspace 1.2.15\null \nobreakspace\textup{{\textup  {(iv)}}\null }}), if and only if $\rho_n(a)$ is an equivalence (\lk{section*.87}{Proposition\nobreakspace 1.2.15\null \nobreakspace\textup{{\textup  {(v)}}\null }}).
Because $\rho_n|_{\Mol_n}$ is conservative (\lk{definition.3.1.1}{Definition\nobreakspace 3.1.1\null }), this holds if and only if $a$ is an equivalence, that is, if and only if $f$ is inert.
Pulling back the cartesian square of \lk{proposition.7.1.45}{Proposition\nobreakspace 7.1.45\null } along the monomorphism $\Map_{\Cpd_n}(\Gen(A),\Gen(Y))\hookrightarrow\Map_{\Catn{n}}(A,Y)$ (\lk{theorem.2.6.2}{Theorem\nobreakspace 2.6.2\null }) therefore yields a map $\Map_{(\Mol_n^+)^{\Inert}}(A,Y)\to\Map_{\Cpd_n}(\Gen(A),\Gen(Y))$ whose fibre over $h\colon\Gen(A)\to\Gen(Y)$ is $\fib_{h(v)}(\mu_Y)$.
Since $h(v)=(\walkingid^{n-k})^*\gamma(h(a_A))$ with $h(a_A)\in\Gen_k(Y)$, this fibre is contractible by \lk{theorem.7.2.35}{Theorem\nobreakspace 7.2.35\null }.
Hence $\Map_{(\Mol_n^+)^{\Inert}}(A,Y)\xrightarrow{\simeq}\Map_{\Cpd_n}(\Gen(A),\Gen(Y))\simeq\Gen(Y)(A)$ by \lk{theorem.3.3.12}{Theorem\nobreakspace 3.3.12\null }.

\emph{Assertion~\lk{section*.737}{\textup{{\textup  {(ii)}}\null }}.}
By~\lk{section*.736}{\textup{{\textup  {(i)}}\null }}, $(\Gen\circ\rho_n^{\Inert})|_{\cA^+}\colon\cA^+\to\Atom_n$ is fully faithful.
For every $0\leq k\leq n$ and every $k$-atom $A\in\Atom_n$, its unique active mark $a_A\colon c_k\actto A$ (\lk{definition.3.3.1}{Definition\nobreakspace 3.3.1\null }, \lk{lemma.3.4.5}{Lemma\nobreakspace 3.4.5\null }) yields the object $(A,(\walkingid^{n-k})^*a_A)\in\cA^+$ with generating computad $\Gen(A)$, so $(\Gen\circ\rho_n^{\Inert})|_{\cA^+}$ is essentially surjective.
\end{proof}

\begin{definition}[The embedding of atoms into $(\Mol_n^+)^{\Inert}$]
\label{def:mocc-atom-embedding}
For $n\geq0$, define the fully faithful functor $\Atom_n\hookrightarrow(\Mol_n^+)^{\Inert}$ as the composite of an inverse of the equivalence $(\Gen\circ\rho_n^{\Inert})|_{\cA^+}\colon\cA^+\xrightarrow{\simeq}\Atom_n$ (\lk{section*.737}{Proposition\nobreakspace 7.2.38\null \nobreakspace\textup{{\textup  {(ii)}}\null }}) with the full inclusion $\cA^+\hookrightarrow(\Mol_n^+)^{\Inert}$ (\lk{convention.7.2.37}{Convention\nobreakspace 7.2.37\null }).
For every $Y\in\Mol_n^+$, write
\[
  (\Atom_n)_{/Y}:=\Atom_n\mathop{\times}_{(\Mol_n^+)^{\Inert}}\bigl((\Mol_n^+)^{\Inert}\bigr)_{/Y}.
\]
\end{definition}

\begin{corollary}[Atomic slices of $\Mol_n^+$ identify with computad slices]
\label{cor:mocc-atomic-slices}
For every $n\geq0$ and every $Y\in\Mol_n^+$, realization induces an equivalence of slice $\infty$-categories
\[
  (\Atom_n)_{/Y}\;\xrightarrow{\ \simeq\ }\;(\Atom_n)_{/\Gen(Y)},
\]
natural in inert morphisms of $Y$.
\end{corollary}
\begin{proof}[prf:mocc-atomic-slices]
Let $(A,f),(B,g)\in(\Atom_n)_{/Y}$ (\lk{definition.7.2.39}{Definition\nobreakspace 7.2.39\null }).
The mapping space from $(A,f)$ to $(B,g)$ in $(\Atom_n)_{/Y}$ is the homotopy fibre of $g_*\colon\Map_{(\Mol_n^+)^{\Inert}}(A,B)\to\Map_{(\Mol_n^+)^{\Inert}}(A,Y)$ over $f$.
By \lk{section*.736}{Proposition\nobreakspace 7.2.38\null \nobreakspace\textup{{\textup  {(i)}}\null }}, $g_*$ is identified with $\Gen(g)_*\colon\Map_{\Cpd_n}(\Gen(A),\Gen(B))\to\Map_{\Cpd_n}(\Gen(A),\Gen(Y))$, whose fibre over $\Gen(f)$ is the mapping space in $(\Atom_n)_{/\Gen(Y)}$.
Hence $(\Atom_n)_{/Y}\to(\Atom_n)_{/\Gen(Y)}$ is fully faithful.
Essential surjectivity is \lk{section*.736}{Proposition\nobreakspace 7.2.38\null \nobreakspace\textup{{\textup  {(i)}}\null }} applied to objects.
\end{proof}

\begin{remark}[An occurrence is the derivative of free attachment]
\label{rem:mocc-occurrence-derivative-slogan}
Conceptually, an occurrence is the derivative of free attachment.
To locate where an $n$-cell $x$ occurs in a molecule $(Y,q)$, one adjoins a new generator $x^+$ parallel to $x$ and keeps the cells of $x^+$-degree one that retract to $q$ (\lk{definition.7.2.1}{Definition\nobreakspace 7.2.1\null }).
Each such cell uses $x^+$ once and records a slot of $q$ where $x$ is inserted; by \lk{corollary.7.2.4}{Corollary\nobreakspace 7.2.4\null }, these one-hole lifts identify with the occurrences of $x$ in $Y$ via $\fib_x(\mu_Y)\simeq\Lift_n(Y;x,q)$.
The degree-one part of an attachment is its linear term, just as the derivative is the linear term of a function.
For $n\geq2$ and $\Gen_n(Y)\neq\varnothing$, the proofs of \lk{proposition.7.2.25}{Proposition\nobreakspace 7.2.25\null } and \lk{proposition.7.2.34}{Proposition\nobreakspace 7.2.34\null } compute the occurrence fibres of the identity-extended $k$-generators with $k<n$ in this way: they adjoin endomorphisms and take degree one in the new generators (\lk{proposition.7.2.23}{Proposition\nobreakspace 7.2.23\null }).
\end{remark}

\section{Globular molecules and \texorpdfstring{$\Theta_n$}{Theta\_n}}
\label{sec:mocc-globular}

Every globular $n$-molecule is total, and $\Theta_n$ embeds fully into $\Mol_n^+$ (\lk{proposition.7.3.15}{Proposition\nobreakspace 7.3.15\null }).
In particular, $\Mol_1^+\simeq\Delta$ (\lk{corollary.7.3.17}{Corollary\nobreakspace 7.3.17\null }).

\begin{definition}[Total molecules]
\label{def:mocc-total-molecules}
Let $n\geq0$.
An $n$-molecule $(Y,q)\in\Mol_n$ is \emph{total} if its evaluation map $\mu_Y\colon\Occ(Y)\to\Map(c_n,Y)$ (\lk{definition.7.1.21}{Definition\nobreakspace 7.1.21\null }; for $n=0$, \lk{convention.7.1.47}{Convention\nobreakspace 7.1.47\null }) is an equivalence.
\end{definition}

\subsection{Gluing in \texorpdfstring{$\CatInf$}{Cat\_infty} and the Segal model}
\label{sec:mocc-gluing-segal}

\begin{lemma}[Representables in a pushout along a fully faithful functor]
\label{lem:mocc-representable-pushout}
Let
\[
  \dg{92}{117.84991pt}{27.35423pt}{27.35423pt}
\]
be a pushout square in $\CatInf$ in which $i\colon\cK\hookrightarrow\cX$ is fully faithful.
Write $i_!\dashv i^*\colon\PSh(\cX)\to\PSh(\cK)$ and $u_!\dashv u^*\colon\PSh(\cK')\to\PSh(\cK)$ for the left Kan extension adjunctions, with units $\eta_i,\eta_u$ and counit $\varepsilon_i$.
Let $v\in\cX$, put $S_v:=i^*(\yo_{\cX}(v))\in\PSh(\cK)$ and $G_v:=u_!(S_v)\in\PSh(\cK')$, and form the pushout in $\PSh(\cX)$,
\[
  F_v:=\yo_{\cX}(v)\mathop{\amalg}_{i_!(S_v)}i_!\bigl(u^*u_!S_v\bigr),
\]
along $\varepsilon_i\colon i_!i^*\yo_{\cX}(v)\to \yo_{\cX}(v)$ and $i_!(\eta_u)\colon i_!(S_v)\to i_!(u^*u_!S_v)$.
Then:
\begin{enumerate}[label=\textup{(\roman*)}]
  \item\ilb{item:mocc-representable-pushout-representable}
    The composite $u^*(G_v)\xrightarrow{\eta_i}i^*i_!(u^*u_!S_v)\to i^*(F_v)$ is an equivalence and equips $(F_v,G_v)$ with an object structure in $\PSh(\cP)\simeq\PSh(\cX)\times_{\PSh(\cK)}\PSh(\cK')$ equivalent to $\yo_{\cP}(\iota(v))$.
  \item\ilb{item:mocc-representable-pushout-mapping-spaces}
    For every $w\in\cX$, evaluation at $w$ yields an equivalence
    \[
      \Map_{\cP}\bigl(\iota(w),\iota(v)\bigr)\;\simeq\;F_v(w)\;\simeq\;\Map_{\cX}(w,v)\mathop{\amalg}_{(i_!S_v)(w)}\bigl(i_!u^*u_!S_v\bigr)(w).
    \]
  \item\ilb{item:mocc-representable-pushout-ess-surj}
    If $u\colon\cK\to\cK'$ is essentially surjective, then $\iota\colon\cX\to\cP$ is essentially surjective.
\end{enumerate}
\end{lemma}
\begin{proof}[prf:mocc-representable-pushout]
For all $\cA\in\widehat{\Cat}_\infty$ and $\cB\in\CatInf$, we have $\Map_{\widehat{\Cat}_\infty}(\cA,\PSh(\cB))\simeq\Map_{\widehat{\Cat}_\infty}(\cB,\Fun(\cA,\Spa)^{\op})$, so $\PSh(-)\colon\CatInf^{\op}\to\widehat{\Cat}_\infty$ sends colimits in $\CatInf$ to limits in $\widehat{\Cat}_\infty$.
Hence $\PSh(\cP)\simeq\PSh(\cX)\times_{\PSh(\cK)}\PSh(\cK')$.

\emph{Assertions~\lk{section*.740}{\textup{{\textup  {(i)}}\null }} and~\lk{section*.741}{\textup{{\textup  {(ii)}}\null }}.}
Fix $v\in\cX$.
Because $i\colon\cK\hookrightarrow\cX$ is fully faithful, the unit $\eta_i\colon\id_{\PSh(\cK)}\xrightarrow{\simeq}i^*i_!$ is an equivalence (\cite[{Corollary~7.3.6.15, \href{https://kerodon.net/tag/030S}{Tag\nobreakspace 030S}}]{Lur18}, \cite[{Corollary~7.3.6.3, \href{https://kerodon.net/tag/030B}{Tag\nobreakspace 030B}}]{Lur18}).
Applying the colimit-preserving restriction functor $i^*$ to the pushout defining $F_v$ gives the equivalence
\[
  i^*(F_v)\;\simeq\;S_v\mathop{\amalg}_{i^*i_!(S_v)}i^*i_!(u^*u_!S_v).
\]
By the triangle identity $i^*(\varepsilon_i)\circ\eta_i(S_v)\simeq\id_{S_v}$ and two-out-of-three, the left leg $i^*(\varepsilon_i)\colon i^*i_!(S_v)\to S_v$ is an equivalence.
Therefore the opposite leg $i^*i_!(u^*u_!S_v)\to i^*(F_v)$ is an equivalence; this yields an equivalence
\[
  \alpha_v\colon u^*(G_v)=u^*u_!S_v\xrightarrow[\ \simeq\ ]{\ \eta_i\ }i^*i_!(u^*u_!S_v)\xrightarrow{\ \simeq\ }i^*(F_v)
\]
and hence an object $(F_v,G_v,\alpha_v)\in\PSh(\cP)$.

Let $(F,G,\alpha)\in\PSh(\cP)$ (with $\alpha\colon i^*F\xrightarrow{\simeq}u^*G$).
Writing $\Map_{\PSh(\cX)}(F_v,F)$ as a pullback and applying the adjunction equivalences $i_!\dashv i^*$ yields a pair of pullback squares in $\Spa$,
\[
  \dg{93}{422.73541pt}{28.51381pt}{30.00934pt}
\]
where $\alpha$ identifies $i^*F\simeq u^*G$ in the bottom row and $\alpha_v$ identifies the middle vertical arrow with $i^*$.
By pasting pullbacks, the outer square is cartesian.
Its bottom composite $\eta_u^*\circ u^*\colon\Map_{\PSh(\cK')}(u_!S_v,G)\xrightarrow{\simeq}\Map_{\PSh(\cK)}(S_v,u^*G)$ is the adjunction equivalence of $u_!\dashv u^*$.
Hence the top composite is an equivalence, and the Yoneda lemma (\cite[{Proposition~8.3.1.3, \href{https://kerodon.net/tag/03M5}{Tag\nobreakspace 03M5}}]{Lur18}, \cite[{Proposition~8.4.2.5, \href{https://kerodon.net/tag/03W6}{Tag\nobreakspace 03W6}}]{Lur18}) gives the equivalences
\[
  \Map_{\PSh(\cP)}\bigl((F_v,G_v),(F,G)\bigr)\;\xrightarrow{\ \simeq\ }\;\Map_{\PSh(\cX)}\bigl(\yo_{\cX}(v),F\bigr)\;\simeq\;F(v)\;=\;\bigl(\iota^*(F,G)\bigr)(v),
\]
naturally in $(F,G)\in\PSh(\cP)$.
By full faithfulness of the Yoneda embedding (\cite[{Theorem~8.3.3.13, \href{https://kerodon.net/tag/03NJ}{Tag\nobreakspace 03NJ}}]{Lur18}), $(F_v,G_v)\simeq \yo_{\cP}(\iota(v))$, proving~\lk{section*.740}{\textup{{\textup  {(i)}}\null }}.
Evaluating at every $w\in\cX$ gives~\lk{section*.741}{\textup{{\textup  {(ii)}}\null }}.

\emph{Assertion~\lk{section*.742}{\textup{{\textup  {(iii)}}\null }}.}
Let $j\colon\cP_0\hookrightarrow\cP$ be the full subcategory spanned by the essential image of $\iota$.
Since $u\colon\cK\to\cK'$ is essentially surjective and $\iota'\circ u\simeq\iota\circ i$, $\iota'$ also factors through $j\colon\cP_0\hookrightarrow\cP$.
By the universal property of the pushout $\cP=\cX\amalg_{\cK}\cK'$, the resulting cocone defines a functor $r\colon\cP\to\cP_0$ with $j\circ r\simeq\id_{\cP}$.
By full faithfulness of $j$, we also have $r\circ j\simeq\id_{\cP_0}$, so $j$ is an equivalence and $\iota$ is essentially surjective.
\end{proof}

\begin{lemma}[Direction-one completeness]
\label{lem:mocc-direction-one-completeness}
Let $d\geq1$.
\begin{enumerate}[label=\textup{(\roman*)}]
  \item\ilb{item:mocc-direction-one-completeness-first-simplicial} For every $X\in\Catn{d}$ (\lk{theorem.A.3.6}{Theorem\nobreakspace A.3.6\null }) and every $\vec m=(m_2,\dots,m_d)\in(\Delta^{\op})^{d-1}$, the simplicial space $X_{\bullet,\vec m}$ is a complete Segal space.
  \item\ilb{item:mocc-direction-one-completeness-reflective-category-category-valued-diagrams} The nerve identifies $\Catn{d}$ with the full subcategory
  \[
    \Catn{d}\hookrightarrow\Fun\bigl((\Delta^{\op})^{d-1},\CatInf\bigr),
  \]
  spanned by those functors $\cX\colon\vec m\mapsto\cX_{\bullet,\vec m}$ whose $0$-level $\vec m\mapsto\cX_{0,\vec m}$ is constant at some space $\Pi$ and that satisfy $\Map_{\cX_\bullet}(u,v)\in\Catn{d-1}$ for every $u,v\in\Pi$.
\end{enumerate}
\end{lemma}
\begin{proof}[prf:mocc-direction-one-completeness]
\emph{Assertion~\lk{section*.744}{\textup{{\textup  {(i)}}\null }}.}
We induct on $d\geq1$.
The case $d=1$ holds by definition of $\Catn{1}=\CatInf$.
For $d=2$ and every $x,y\in X_{0,0}$, write $X(x,y):=\fib_{(x,y)}(X_{1,\bullet}\to X_{0,0}\times X_{0,0})$.
Completeness of $X_{\bullet,0}$ holds by definition, and for every $m\geq1$ the Segal decomposition $X_{\bullet,m}\simeq X_{\bullet,1}\times_{X_{\bullet,0}}\cdots\times_{X_{\bullet,0}}X_{\bullet,1}$ reduces completeness of $X_{\bullet,m}$ to completeness of $X_{\bullet,1}$.
Fix $x,y\in X_{0,0}$, and suppose $\alpha\colon f\Rightarrow g$ in $X(x,y)$ has a horizontal inverse $\beta\colon f'\Rightarrow g'$ in $X(y,x)$; then $f,g,f',g'$ are equivalences in $X_{\bullet,0}$ and $\beta\ast\alpha$ is an equivalence in $X(x,x)$.
By bifunctoriality of horizontal composition, $\beta\ast\alpha\simeq(\beta\ast\id_g)\circ(\id_{f'}\ast\alpha)\simeq(\id_{g'}\ast\alpha)\circ(\beta\ast\id_f)$ in the homotopy category of $X(x,x)$.
Since $f'$ and $g'$ are equivalences in $X_{\bullet,0}$, postcomposition with them induces equivalences $X(x,y)\xrightarrow{\simeq}X(x,x)$, so $\alpha$ is invertible in $X(x,y)$ and hence in $(X_{1,\bullet})_{\mathrm{eq}}$.
Since $X_{1,\bullet}$ and $X_{\bullet,0}$ are complete, $s_0^{(1)}\colon X_{0,1}\xrightarrow{\simeq}(X_{\bullet,1})_{\mathrm{eq}}$.
For $d\geq3$, fixing $\vec m=(m_2,m_3,\dots,m_d)\in(\Delta^{\op})^{d-1}$ gives a reduced double Segal space $Z_{m_1,m'_2}:=X_{m_1,m'_2,m_3,\dots,m_d}$; for every $x,y\in X_{0,\vec 0}$, its mapping space $Z(x,y)_\bullet=X(x,y)_{\bullet,m_3,\dots,m_d}$ is complete by the induction hypothesis, so $Z\in\Catn{2}$ and the $d=2$ case at $m'_2=m_2$ gives $X_{\bullet,\vec m}\in\CatInf$.

\emph{Assertion~\lk{section*.745}{\textup{{\textup  {(ii)}}\null }}.}
By~\lk{section*.744}{\textup{{\textup  {(i)}}\null }}, every $X\in\Catn{d}$ satisfies the stated conditions.
Conversely, let $\cX\in\Fun((\Delta^{\op})^{d-1},\CatInf)$ have constant $0$-level $\Pi$, and suppose that for every $u,v\in\Pi$, we have $\Map_{\cX_\bullet}(u,v)\in\Catn{d-1}$.
Then direction-$1$ reducedness, Segal, and completeness at $\vec 0$ hold by assumption, while the remaining directions hold fibrewise over the constant space $\Pi\times\Pi$.
\end{proof}

\subsection{Linearization and the directed totality criterion}
\label{subsec:mocc-directed-totality}

\subsubsection{Degree-one linearization of graded colimits}
\label{sec:ctot-deg-one}

\begin{notation}[Degree-one Segal objects over $\Bdeloop{d}\N$]
\label{not:ctot-deg-one-setting}
Fix $d \geq 1$ and $H \in \Catn{d}$, and write $B := \Bdeloop{d}\N \in \Catn{d}$ (\lk{definition.2.3.11}{Definition\nobreakspace 2.3.11\null }) with reduced complete Segal nerve $N_d(B) \simeq G_{\N} = G_{\N}^{(d)}$ (\lk{construction.2.3.6}{Construction\nobreakspace 2.3.6\null }, \lk{theorem.A.3.6}{Theorem\nobreakspace A.3.6\null }).
For each $\mathbf m = (m_1,\ldots,m_d) \in (\Delta^{\op})^d$, the set $(N_d B)_{\mathbf m} = \N^{\Phi_d^\circ(\mathbf m)}$ consists of arrays $a\colon \Phi_d^\circ(\mathbf m) \to \N$ (\lk{definition.2.3.5}{Definition\nobreakspace 2.3.5\null }), and every operator $\vec\alpha\colon \mathbf m' \to \mathbf m$ in $\Delta^d$ acts by summing disjoint subsets of entries of $a$ via $\Phi_d(\vec\alpha)$, so the total sum $\Sigma(a) := \sum_{\mathbf i \in \Phi_d^\circ(\mathbf m)} a(\mathbf i) \in \N$ cannot increase under $\vec\alpha^*$.
Consequently, for $k \in \{0,1\}$, the arrays of total sum at most $k$ form subfunctors
\[
  i_0\colon \{0\} = B^{\leq 0} \hookrightarrow N_d(B),
  \qquad
  j\colon B^{\leq 1} \hookrightarrow N_d(B)
\]
in $\cX_d := \Fun((\Delta^{\op})^d,\Spa)$.
Explicitly, $(B^{\leq 1})_{\mathbf m}$ is the discrete set consisting of the zero array $\mathbf 0$ and the unit arrays $\mathbf e_{\mathbf s}$ ($\mathbf s = (s_1,\ldots,s_d) \in \Phi_d^\circ(\mathbf m)$) having $1$ in entry $\mathbf s$ and $0$ elsewhere.
Categories of objects under $N_d(H)$ and over $N_d(H)\times B^{\leq 1}$ or $N_d(H)\times N_d(B)$, or under $H$ and over $H\times B$, are formed with respect to the zero section $(\id,\mathbf 0)$.
Categories of objects under and over $N_d(H)$ or $H$ are formed with respect to the identity.
For $Y \in (\cX_d)_{N_d(H)/\;/\,(N_d(H)\times B^{\leq 1})}$, $\mathbf m \in (\Delta^{\op})^d$, and $a \in (B^{\leq 1})_{\mathbf m}$, denote by
\[
  Y_{\mathbf m,a} := \fib_a\bigl(Y_{\mathbf m} \longrightarrow (B^{\leq 1})_{\mathbf m}\bigr)
\]
the fibre over $a$; notice that $Y_{\mathbf m,\mathbf 0} \simeq (Y \times_{B^{\leq 1}} \{0\})_{\mathbf m}$.
Let
\[
  \mathcal E^{\leq 1}_d(H) \;\subseteq\; (\cX_d)_{N_d(H)/\;/\,(N_d(H)\times B^{\leq 1})}
\]
be the full subcategory spanned by those $Y$ satisfying:
\begin{enumerate}[label=\textup{(\arabic*)}]
  \item the structure map $N_d(H) \to Y \times_{B^{\leq 1}} \{0\}$ is an equivalence in $(\cX_d)_{/N_d(H)}$;
  \item for every $1 \leq r \leq d$, every $\mathbf m = (m_1,\ldots,m_d)$ with $m_r \geq 1$, and every $a \in (B^{\leq 1})_{\mathbf m}$, the direction-$r$ Segal map on fibres
  \[
    Y_{\mathbf m,a}
    \longrightarrow
    Y_{\mathbf m[r \mapsto 1],\,a|_1}
    \mathop{\times}_{Y_{\mathbf m[r \mapsto 0],\,\mathbf 0}}
    \cdots
    \mathop{\times}_{Y_{\mathbf m[r \mapsto 0],\,\mathbf 0}}
    Y_{\mathbf m[r \mapsto 1],\,a|_{m_r}}
  \]
  is an equivalence in $\Spa$, where $\mathbf m[r \mapsto k]$ replaces $m_r$ by $k$ and $a|_s \in (B^{\leq 1})_{\mathbf m[r \mapsto 1]}$ ($1 \leq s \leq m_r$) is the restriction of $a$ to the $s$-th spine edge $[1] \cong \{s-1 < s\} \hookrightarrow [m_r]$.
\end{enumerate}
\end{notation}

\begin{lemma}[Degree-zero and degree-one pushforwards preserve reduced complete Segal spaces]
\label{lem:ctot-deg-one-pushforward}
Let $d \geq 1$, $H \in \Catn{d}$, and $B = \Bdeloop{d}\N$ (\lk{definition.2.3.11}{Definition\nobreakspace 2.3.11\null }).
\begin{enumerate}[label=\textup{(\roman*)}]
  \item\ilb{item:ctot-deg-one-pushforward-colimits}
  The full subcategory $\mathcal E^{\leq 1}_d(H) \subseteq (\cX_d)_{N_d(H)/\;/\,(N_d(H)\times B^{\leq 1})}$ of \lk{notation.7.3.4}{Notation\nobreakspace 7.3.4\null } is closed under all small colimits.
  \item\ilb{item:ctot-deg-one-pushforward-zero}
  For every $W \in (\Catn{d})_{H/\;/H}$, the pushforward $(\id_{N_d H} \times i_0)_*(N_d W)$ along the monomorphism $\id_{N_d H} \times i_0\colon N_d(H) \times \{0\} \hookrightarrow N_d(H) \times N_d(B)$ is a reduced complete $d$-fold Segal space, defining an object of $(\Catn{d})_{H/\;/\,(H\times B)}$ whose pullback along $\id_{N_d H} \times i_0$ is $N_d W$.
  \item\ilb{item:ctot-deg-one-pushforward-one}
  For every $Y \in \mathcal E^{\leq 1}_d(H)$, the pushforward $(\id_{N_d H} \times j)_*(Y)$ along the monomorphism $\id_{N_d H} \times j\colon N_d(H) \times B^{\leq 1} \hookrightarrow N_d(H) \times N_d(B)$ is a reduced complete $d$-fold Segal space, defining an object of $(\Catn{d})_{H/\;/\,(H\times B)}$ whose pullback along $\id_{N_d H} \times j$ is $Y$.
\end{enumerate}
\end{lemma}
\begin{proof}[prf:ctot-deg-one-pushforward]
\emph{Assertion~\lk{section*.748}{\textup{{\textup  {(i)}}\null }}.}
Let $I$ be a small $\infty$-category and let $i \mapsto Y^{(i)}$ be a diagram in $\mathcal E^{\leq 1}_d(H)$, with colimit $Y$ formed in $(\cX_d)_{N_d(H)/\;/\,(N_d(H)\times B^{\leq 1})}$.
Colimits in $(\cX_d)_{N_d(H)/\;/\,(N_d(H)\times B^{\leq 1})}$ are computed pointwise at each $\mathbf m \in (\Delta^{\op})^d$ and fibrewise over the discrete set $(B^{\leq 1})_{\mathbf m}$.
Over $a = \mathbf 0$, every $Y^{(i)}_{\mathbf m,\mathbf 0}$ is equivalent to the initial object $(N_d H)_{\mathbf m}$ of $\Spa_{(N_d H)_{\mathbf m}/}$, so $Y_{\mathbf m,\mathbf 0} \simeq (N_d H)_{\mathbf m}$ even when $I = \varnothing$; thus condition~(1) holds, and condition~(2) at $a = \mathbf 0$ holds because $N_d(H)$ is Segal (\lk{theorem.A.3.6}{Theorem\nobreakspace A.3.6\null }).
Over any unit array $a = \mathbf e_{\mathbf s}$ ($\mathbf s = (s_1,\ldots,s_d) \in \Phi_d^\circ(\mathbf m)$), the fibre of $N_d(H) \times \{0\}$ is empty, so $Y_{\mathbf m,\mathbf e_{\mathbf s}} \simeq \colim_{i \in I} Y^{(i)}_{\mathbf m,\mathbf e_{\mathbf s}}$ is an ordinary colimit in $\Spa$.
In direction $1 \leq r \leq d$, the slice $a|_{s_r}$ is the unit array $\mathbf e_{\mathbf s[r \mapsto 1]}$ while $a|_t = \mathbf 0$ for every $t \neq s_r$.
Hence in the direction-$r$ Segal fibre product for $Y^{(i)}_{\mathbf m,\mathbf e_{\mathbf s}}$, only the $s_r$-th factor $Y^{(i)}_{\mathbf m[r \mapsto 1],\,a|_{s_r}}$ depends on $i$, while every remaining factor $(N_d H)_{\mathbf m[r \mapsto 1]}$ and every base $(N_d H)_{\mathbf m[r \mapsto 0]}$ is constant in $i$.
Because pullbacks in $\Spa$ preserve all small colimits (\cite[{Corollary~7.7.3.23, \href{https://kerodon.net/tag/05V5}{Tag\nobreakspace 05V5}}]{Lur18}), taking $\colim_{i \in I}$ preserves the direction-$r$ Segal equivalence, proving condition~(2) for $Y$.

\emph{Assertions~\lk{section*.749}{\textup{{\textup  {(ii)}}\null }} and~\lk{section*.750}{\textup{{\textup  {(iii)}}\null }}.}
We treat both assertions uniformly by setting $k \in \{0,1\}$, $u_k := \id_{N_d H} \times (B^{\leq k} \hookrightarrow N_d B)$, and taking $Y_0 := N_d W$ (when $k = 0$) or $Y_1 := Y \in \mathcal E^{\leq 1}_d(H)$ (when $k = 1$).
Because $u_k$ is a monomorphism in the $\infty$-topos $\cX_d$, its base-change pullback $u_k^*\colon (\cX_d)_{/(N_d H \times N_d B)} \to (\cX_d)_{/(N_d H \times B^{\leq k})}$ admits a right adjoint $(u_k)_*$ with invertible counit $u_k^*(u_k)_* Y_k \xrightarrow{\simeq} Y_k$: for every $Z \to N_d(H) \times B^{\leq k}$, we have $u_k^* (u_k)_! Z \simeq Z$, so
\[
  \Map_{/(N_d H \times B^{\leq k})}\bigl(Z,\, u_k^* (u_k)_* Y_k\bigr)
  \;\simeq\; \Map_{/(N_d H \times N_d B)}\bigl((u_k)_! Z,\, (u_k)_* Y_k\bigr)
  \;\simeq\; \Map_{/(N_d H \times B^{\leq k})}(Z, Y_k).
\]
Moreover, since $N_d(H) \times \{0\}$ lies in the image of $u_k$, the structure map $N_d(H) \to Y_k$ adjoints to a structure map $N_d(H) \to (u_k)_* Y_k$ over $N_d(H) \times N_d(B)$.

It remains to verify that $X := (u_k)_* Y_k$ is a reduced complete $d$-fold Segal space (\lk{definition.1.1.13}{Definition\nobreakspace 1.1.13\null }).
Since both $N_d(H)$ and $N_d(B) \simeq G_{\N}$ are reduced complete $d$-fold Segal spaces (\lk{theorem.A.3.6}{Theorem\nobreakspace A.3.6\null }, \lk{lemma.2.3.8}{Lemma\nobreakspace 2.3.8\null }, \lk{lemma.2.3.9}{Lemma\nobreakspace 2.3.9\null }), $X$ is local with respect to a generating localization morphism $f\colon K \to L$ in $\cX_d$ if and only if for every morphism $\alpha = (\alpha_H, a)\colon L \to N_d(H) \times N_d(B)$, the induced map on fibres over $\alpha$ and $\alpha \circ f$,
\[
  \Map_{/(N_d H \times N_d B)}\bigl((L,\alpha),\, X\bigr)
  \longrightarrow
  \Map_{/(N_d H \times N_d B)}\bigl((K,\alpha \circ f),\, X\bigr),
\]
is an equivalence.
By $u_k^* \dashv (u_k)_*$, this map identifies with
\begin{equation}\label{eq:ctot-pushforward-test}
  \Map_{/(N_d H \times B^{\leq k})}\bigl(L \times_{N_d B} B^{\leq k},\, Y_k\bigr)
  \longrightarrow
  \Map_{/(N_d H \times B^{\leq k})}\bigl(K \times_{N_d B} B^{\leq k},\, Y_k\bigr).
\end{equation}
The conditions of \lk{definition.1.1.13}{Definition\nobreakspace 1.1.13\null } are tested by three classes of maps $f\colon K \to L$: the inclusions of a vertex in the trailing directions for reducedness, the spine inclusions for the Segal condition, and the inclusion of a vertex into the discrete nerve $\mathrm{N}J$ of \lk{notation.2.2.1}{Notation\nobreakspace 2.2.1\null } for completeness.
The last class suffices because on a Segal row $W$, restriction to a vertex $\Map(\mathrm{N}J,W)\to W_0$ is a retraction of the map of \lk{proposition.A.3.12}{Proposition\nobreakspace A.3.12\null }, so one of them is an equivalence if and only if the other is.
We verify that \lk{equation.7.4}{Equation\nobreakspace 7.4\null } is an equivalence for each class.

\emph{Reducedness and completeness.}
Whenever $a\colon L \to N_d(B)$ factors through $\{0\} \hookrightarrow B^{\leq k}$, we have $L \times_{N_d B} B^{\leq k} \simeq L$ and $K \times_{N_d B} B^{\leq k} \simeq K$, both lying over $\{0\}$, so \lk{equation.7.4}{Equation\nobreakspace 7.4\null } simplifies to
\[
  \Map_{/N_d H}(L,\, Y_k \times_{B^{\leq k}} \{0\})
  \longrightarrow
  \Map_{/N_d H}(K,\, Y_k \times_{B^{\leq k}} \{0\}).
\]
This map is an equivalence because $Y_k \times_{B^{\leq k}} \{0\}$ is $N_d(W)$ (for $k = 0$) or $N_d(H)$ (for $k = 1$), both of which are reduced complete $d$-fold Segal spaces.
Now check that $a$ indeed factors through $\{0\}$ in both cases:
\begin{itemize}
  \item For reducedness ($1 \leq i < d$, $m_i = 0$, $L = \Delta^{\mathbf m} := \Delta^{m_1} \boxtimes \cdots \boxtimes \Delta^{m_d}$ and $K = \Delta^{(m_1,\ldots,m_{i-1},0,\ldots,0)}$), $(N_d B)_{\mathbf m} = \{0\}$, so every $a\colon \Delta^{\mathbf m} \to N_d(B)$ factors through $\{0\}$.
  \item For completeness ($1 \leq i \leq d$, $m_1,\ldots,m_{i-1} \geq 0$, $K = \Delta^{(m_1,\ldots,m_{i-1},0,\ldots,0)} \hookrightarrow \Delta^{(m_1,\ldots,m_{i-1})} \boxtimes \mathrm{N}J \boxtimes \Delta^{0^{d-i}} = L$), completeness of $N_d(B)$ (\lk{lemma.2.3.8}{Lemma\nobreakspace 2.3.8\null }, \lk{lemma.2.3.9}{Lemma\nobreakspace 2.3.9\null }) gives $\Map(L, N_d B) \xrightarrow{\simeq} \Map(K, N_d B) = \{0\}$, so every $a\colon L \to N_d(B)$ factors through $\{0\}$.
\end{itemize}

\emph{Segal condition.}
Fix $1 \leq r \leq d$ and $\mathbf m = (m_1,\ldots,m_d)$ with $m_r \geq 2$.
Let $L := \Delta^{\mathbf m}$ and let $K := \Delta^{(m_1,\ldots,m_{r-1})} \boxtimes I[m_r] \boxtimes \Delta^{(m_{r+1},\ldots,m_d)} \hookrightarrow L$ be the direction-$r$ Segal spine inclusion, where $I[m_r] = \Delta^{\{0,1\}} \amalg_{\Delta^{\{1\}}} \cdots \amalg_{\Delta^{\{m_r-1\}}} \Delta^{\{m_r-1,m_r\}} \subseteq \Delta^{m_r}$.
Fix $\alpha = (\alpha_H, a)\colon L \to N_d(H) \times N_d(B)$, corresponding to an array $a \in \N^{\Phi_d^\circ(\mathbf m)}$.
For every sub-box $Q = \prod_{l=1}^d [u_l, v_l]$ ($0 \leq u_l \leq v_l \leq m_l$), let $\Delta^Q := \Delta^{[u_1,v_1]} \boxtimes \cdots \boxtimes \Delta^{[u_d,v_d]} \subseteq L$ be the corresponding representable subfunctor and define its weight
\[
  w_a(Q) \;:=\; \sum_{u_1 < i_1 \leq v_1} \cdots \sum_{u_d < i_d \leq v_d} a(i_1,\ldots,i_d) \;\in\; \N
\]
(interpreted as $0$ whenever $u_l = v_l$ for some $l$).
Let $\mathcal F_k(a)$ be the finite poset of sub-boxes $Q$ satisfying $w_a(Q) \leq k$, ordered by inclusion.

For any $\mathbf p = (p_1,\ldots,p_d) \in (\Delta^{\op})^d$ and any simplex $\sigma = (\sigma_1,\ldots,\sigma_d) \in L_{\mathbf p} = \prod_{l=1}^d \Hom_\Delta([p_l],[m_l])$, set $Q(\sigma) := \prod_{l=1}^d [\sigma_l(0), \sigma_l(p_l)]$.
In each coordinate $l$, the nonempty subintervals $(\sigma_l(t-1), \sigma_l(t)]$ ($1 \leq t \leq p_l$) partition $(\sigma_l(0), \sigma_l(p_l)]$, so the total sum of the pulled-back array $\sigma^*(a) \in \N^{\Phi_d^\circ(\mathbf p)}$ equals $w_a(Q(\sigma))$ (\lk{definition.2.3.5}{Definition\nobreakspace 2.3.5\null }).
Hence $\sigma$ lies in $(L \times_{N_d B} B^{\leq k})_{\mathbf p}$ if and only if $Q(\sigma) \in \mathcal F_k(a)$.
Moreover, $\sigma \in (\Delta^Q)_{\mathbf p}$ if and only if $Q(\sigma) \subseteq Q$.
Thus for every $\sigma \in (L \times_{N_d B} B^{\leq k})_{\mathbf p}$, the subposet $\{Q \in \mathcal F_k(a) : Q(\sigma) \subseteq Q\}$ has least element $Q(\sigma)$ and hence contractible nerve.
Evaluating colimits pointwise in $\cX_d$ therefore yields an equivalence
\[
  \colim_{Q \in \mathcal F_k(a)} \Delta^Q \xrightarrow{\ \simeq\ } L \times_{N_d B} B^{\leq k}.
\]
Pulling back along $K \hookrightarrow L$ in the presheaf $\infty$-category $\cX_d$ (\cite[{Corollary~7.7.3.23, \href{https://kerodon.net/tag/05V5}{Tag\nobreakspace 05V5}}]{Lur18}, \cite[{Proposition~7.1.8.2 and its dual, \href{https://kerodon.net/tag/05QG}{Tag\nobreakspace 05QG}}]{Lur18}) gives
\[
  \colim_{Q \in \mathcal F_k(a)} (\Delta^Q \times_L K) \xrightarrow{\ \simeq\ } K \times_{N_d B} B^{\leq k}.
\]
Because $\Map_{/(N_d H \times B^{\leq k})}(-, Y_k)$ converts colimits to limits, it suffices to show that for every $Q = \prod_{l=1}^d [u_l, v_l] \in \mathcal F_k(a)$, the inclusion $\Delta^Q \times_L K \hookrightarrow \Delta^Q$ induces an equivalence after $\Map_{/(N_d H \times B^{\leq k})}(-, Y_k)$.
In coordinate $r$, $\Delta^{[u_r,v_r]} \times_{\Delta^{m_r}} I[m_r]$ is $\Delta^{\{u_r\}} = \Delta^{[u_r,v_r]}$ when $u_r = v_r$ (making the inclusion an identity), and is the Segal spine $I^{[u_r,v_r]} \hookrightarrow \Delta^{[u_r,v_r]}$ of length $v_r - u_r$ when $u_r < v_r$.
In the latter case, write $\mathbf m(Q) = (v_1-u_1,\ldots,v_d-u_d)$ and $a|_Q \in (B^{\leq k})_{\mathbf m(Q)}$, and for $1\leq t\leq v_r-u_r$ let $Q_t$ be obtained from $Q$ by replacing $[u_r,v_r]$ by $[u_r+t-1,u_r+t]$.
The map on fibres over $a|_Q$ (prior to taking fibres over $\alpha_H|_Q$) is the direction-$r$ Segal map
\[
  (Y_k)_{\mathbf m(Q),\,a|_Q}
  \longrightarrow
  (Y_k)_{\mathbf m(Q)[r \mapsto 1],\,a|_{Q_1}}
  \mathop{\times}_{(Y_k)_{\mathbf m(Q)[r \mapsto 0],\,\mathbf 0}}
  \cdots
  \mathop{\times}_{(Y_k)_{\mathbf m(Q)[r \mapsto 0],\,\mathbf 0}}
  (Y_k)_{\mathbf m(Q)[r \mapsto 1],\,a|_{Q_{v_r-u_r}}},
\]
which is an equivalence by Segalness of $N_d(W)$ (when $k = 0$) or condition~(2) of $\mathcal E^{\leq 1}_d(H)$ (when $k = 1$).
Since $N_d(H)$ also satisfies the direction-$r$ Segal equivalence, taking fibres over $\alpha_H|_Q \in (N_d H)_{\mathbf m(Q)}$ yields the desired equivalence.
\end{proof}

\begin{proposition}[Graded colimit preservation of degree-one fibres]
\label{prop:ctot-deg-one-colimits}
Let $d \geq 1$, $H \in \Catn{d}$, and $B = \Bdeloop{d}\N$.
Let $\mathcal C_d(H) \subseteq (\Catn{d})_{H/\;/\,(H \times B)}$ be the full subcategory spanned by objects $H \to Z \to H \times B$ whose degree-$0$ pullback $(N_d Z) \times_{N_d B} \{0\} \to N_d(H)$ is an equivalence.
\begin{enumerate}[label=\textup{(\roman*)}]
  \item\ilb{item:ctot-deg-one-colimits-closure}
  The full subcategory $\mathcal C_d(H) \subseteq (\Catn{d})_{H/\;/\,(H \times B)}$ is closed under all small colimits.
  \item\ilb{item:ctot-deg-one-colimits-adjunction}
  Pullback along $\id_{N_d H} \times j$ restricts to a left adjoint
  \[
    j^*\colon \mathcal C_d(H) \rightleftarrows \mathcal E^{\leq 1}_d(H) : j_*,
  \]
  and in particular preserves all small colimits.
  \item\ilb{item:ctot-deg-one-colimits-fibre}
  For every $d$-cell $q\colon c_d \to H$, the functor
  \[
    \mathcal C_d(H) \longrightarrow \Spa,
    \qquad
    Z \longmapsto \fib_{(q,1)}\Bigl(\Map(c_d, Z) \longrightarrow \Map(c_d, H) \times \N\Bigr),
  \]
  preserves all small colimits.
\end{enumerate}
\end{proposition}
\begin{proof}[prf:ctot-deg-one-colimits]
\emph{Assertion~\lk{section*.752}{\textup{{\textup  {(i)}}\null }}.}
For every $Z \in (\Catn{d})_{H/\;/\,(H \times B)}$, the pullback $i_0^*(Z) := (N_d Z) \times_{N_d B} \{0\}$ is a pullback of reduced complete $d$-fold Segal spaces, hence defines an object of $(\Catn{d})_{H/\;/H}$.
By \lk{lemma.7.3.5}{Lemma\nobreakspace 7.3.5\null }~\lk{section*.749}{\textup{{\textup  {(ii)}}\null }} and full faithfulness of $N_d\colon \Catn{d} \hookrightarrow \cX_d$ (\lk{theorem.A.3.6}{Theorem\nobreakspace A.3.6\null }), for every $W \in (\Catn{d})_{H/\;/H}$ we have natural equivalences
\begin{equations*}[rL]
  \Map_{(\Catn{d})_{H/\;/\,(H \times B)}}\bigl(Z,\, (\id_{N_d H} \times i_0)_* N_d W\bigr)
  &\simeq \Map_{(\cX_d)_{N_d(H)/\;/N_d(H)}}\bigl(i_0^*(N_d Z),\, N_d W\bigr) \\
  &\simeq \Map_{(\Catn{d})_{H/\;/H}}\bigl(i_0^*(Z),\, W\bigr),
\end{equations*}
using that $i_0^*(N_d H \times \{0\}) \simeq N_d H$.
Thus $i_0^*\colon (\Catn{d})_{H/\;/\,(H \times B)} \to (\Catn{d})_{H/\;/H}$ is a left adjoint and therefore preserves all small colimits (\cite[{Corollary~7.1.4.28, \href{https://kerodon.net/tag/02KE}{Tag\nobreakspace 02KE}}]{Lur18}).
Because $H$ is initial in $(\Catn{d})_{H/\;/H}$, the colimit of any small diagram taking values equivalent to $H$ is again $H$; hence $\mathcal C_d(H) = (i_0^*)^{-1}(\{H\})$ is closed under all small colimits in $(\Catn{d})_{H/\;/\,(H \times B)}$.

\emph{Assertion~\lk{section*.753}{\textup{{\textup  {(ii)}}\null }}.}
For every $Z \in \mathcal C_d(H)$, the pullback $j^*(N_d Z) := (N_d Z) \times_{N_d B} B^{\leq 1}$ satisfies condition~(1) of $\mathcal E^{\leq 1}_d(H)$ by definition of $\mathcal C_d(H)$ and condition~(2) because $N_d Z \to N_d B$ is a morphism of Segal $d$-fold spaces (taking fibres over each $a \in (B^{\leq 1})_{\mathbf m}$ preserves Segal equivalences).
Conversely, for every $Y \in \mathcal E^{\leq 1}_d(H)$, \lk{lemma.7.3.5}{Lemma\nobreakspace 7.3.5\null }~\lk{section*.750}{\textup{{\textup  {(iii)}}\null }} gives $j_* Y := (\id_{N_d H} \times j)_*(Y) \in (\Catn{d})_{H/\;/\,(H \times B)}$ with $j^*(j_* Y) \simeq Y$, hence $i_0^*(j_* Y) \simeq Y \times_{B^{\leq 1}} \{0\} \simeq N_d(H)$, so $j_* Y \in \mathcal C_d(H)$.
Since $j^*(N_d H \times \{0\}) \simeq N_d H \times \{0\}$, full faithfulness of $N_d$ gives natural equivalences
\[
  \Map_{\mathcal C_d(H)}(Z, j_* Y)
  \;\simeq\; \Map_{(\cX_d)_{N_d(H)/\;/\,(N_d(H) \times B^{\leq 1})}}\bigl(j^*(N_d Z),\, Y\bigr)
  \;=\; \Map_{\mathcal E^{\leq 1}_d(H)}\bigl(j^*(N_d Z),\, Y\bigr),
\]
establishing $j^* \dashv j_*$.
In particular, $j^*$ preserves all small colimits (\cite[{Corollary~7.1.4.28, \href{https://kerodon.net/tag/02KE}{Tag\nobreakspace 02KE}}]{Lur18}).

\emph{Assertion~\lk{section*.754}{\textup{{\textup  {(iii)}}\null }}.}
Under $(N_d Z)_{1^d} \simeq \Map(c_d, Z)$ (\lk{theorem.A.3.6}{Theorem\nobreakspace A.3.6\null }) and $(N_d B)_{1^d} = \N$ (\lk{lemma.2.3.12}{Lemma\nobreakspace 2.3.12\null }), the fibre $\fib_{(q,1)}(\Map(c_d, Z) \to \Map(c_d, H) \times \N)$ is the pullback along $\{q\} \to (N_d H)_{1^d}$ of $(j^* N_d Z)_{1^d, 1}$.
By~\lk{section*.753}{\textup{{\textup  {(ii)}}\null }} and \lk{lemma.7.3.5}{Lemma\nobreakspace 7.3.5\null }~\lk{section*.748}{\textup{{\textup  {(i)}}\null }}, the composite $Z \mapsto j^*(N_d Z) \mapsto (j^* N_d Z)_{1^d, 1}$ preserves all small colimits into $\Spa_{/(N_d H)_{1^d}}$ (because $(N_d H \times \{0\})_{1^d, 1} = \varnothing$), and pulling back along $\{q\} \to (N_d H)_{1^d}$ preserves all small colimits in $\Spa$ (\cite[{Corollary~7.7.3.23, \href{https://kerodon.net/tag/05V5}{Tag\nobreakspace 05V5}}]{Lur18}).
\end{proof}

\subsubsection{Cartesian one-hole and endomorphism insertion linearization}
\label{sec:ctot-cartesian-one-hole}

\begin{lemma}[Leibniz pushout for products of globes]
\label{lem:ctot-globe-product-pushout}
Let $d \geq 1$.
For $0 \leq a \leq b \leq d$, define objects of $\Catn{d}$ by
\[
  B_{a,b} := c_a \times c_b,
  \qquad
  A_{a,b} := (\partial c_a \times c_b) \mathop{\amalg}_{\partial c_a \times \partial c_b} (c_a \times \partial c_b)
\]
(so $B_{0,b} \simeq c_b$ and $A_{0,b} \simeq \partial c_b$, since $\partial c_0 = \varnothing$ by \lk{notation.1.1.26}{Notation\nobreakspace 1.1.26\null }).
For every $1 \leq a \leq b \leq d$, there is a pushout square in $\Catn{d}$,
\begin{equation}\label{eq:ctot-globe-product-pushout}
  \dg{94}{254.98843pt}{30.2897pt}{30.2897pt}
\end{equation}
where $\nabla\colon B_{a-1,b-1} \amalg_{A_{a-1,b-1}} B_{a-1,b-1} \to B_{a-1,b-1}$ is the fold map, the right vertical arrow satisfies $\pr_2 \circ (\Sigma B_{a-1,b-1} \to B_{a,b}) \simeq \Sigma(\pr_2)\colon \Sigma B_{a-1,b-1} \to \Sigma c_{b-1} \simeq c_b$, and for each of the two summand inclusions $\iota_1,\iota_2\colon B_{a-1,b-1}\to B_{a-1,b-1}\amalg_{A_{a-1,b-1}}B_{a-1,b-1}$, the composite
\[
  \Sigma(c_{a-1}\times\partial c_{b-1})\longrightarrow\Sigma A_{a-1,b-1}\longrightarrow\Sigma B_{a-1,b-1}\xrightarrow{\ \Sigma\iota_j\ }\Sigma\bigl(B_{a-1,b-1} \mathop{\amalg}_{A_{a-1,b-1}} B_{a-1,b-1}\bigr)\longrightarrow A_{a,b}
\]
factors through $c_a\times\partial c_b\to A_{a,b}$.
\end{lemma}
\begin{proof}[prf:ctot-globe-product-pushout]
Let $Q := \{0 < 1\} \times \{0 < 1\}$.
Since $c_k \simeq \Sigma c_{k-1}$ and $\partial c_k \simeq \Sigma \partial c_{k-1}$ for all $k \geq 1$ (\lk{lemma.4.1.5}{Lemma\nobreakspace 4.1.5\null }), every $c_k$ and $\partial c_k$ ($k \geq 1$) is directed over $\{0 < 1\}$ (\lk{definition.6.6.1}{Definition\nobreakspace 6.6.1\null }, \lk{lemma.4.1.2}{Lemma\nobreakspace 4.1.2\null }) with $(0,1)$-hom $c_{k-1}$ and $\partial c_{k-1}$, respectively.
Taking products places $B_{a,b}$, $\partial c_a \times c_b$, $\partial c_a \times \partial c_b$, and $c_a \times \partial c_b$ in $\Catn{d}^{\mathrm{dir}}(Q)$ with homs in $\Catn{d-1}$:
\begin{itemize}
  \item on $(0,0) < (1,0)$ and $(0,1) < (1,1)$: $c_{a-1}$ in $B_{a,b}$ and $c_a \times \partial c_b$, and $\partial c_{a-1}$ in $\partial c_a \times c_b$ and $\partial c_a \times \partial c_b$;
  \item on $(0,0) < (0,1)$ and $(1,0) < (1,1)$: $c_{b-1}$ in $B_{a,b}$ and $\partial c_a \times c_b$, and $\partial c_{b-1}$ in $c_a \times \partial c_b$ and $\partial c_a \times \partial c_b$;
  \item on the maximal pair $(0,0) < (1,1)$: $B_{a-1,b-1}$ in $B_{a,b}$, $\partial c_{a-1} \times c_{b-1}$ in $\partial c_a \times c_b$, $c_{a-1} \times \partial c_{b-1}$ in $c_a \times \partial c_b$, and $\partial c_{a-1} \times \partial c_{b-1}$ in $\partial c_a \times \partial c_b$.
\end{itemize}
By \lk{lemma.6.6.4}{Lemma\nobreakspace 6.6.4\null }~\lk{section*.627}{\textup{{\textup  {(ii)}}\null }}, the pushout $A_{a,b}$ lies in $\Catn{d}^{\mathrm{dir}}(Q)$, agrees with $B_{a,b}$ on every strict pair other than $((0,0),(1,1))$, and on the maximal pair $((0,0),(1,1))$—whose proper subdivisions in $\mathrm{Ch}^\circ((0,0),(1,1))$ are the two incomparable chains $(0,0) < (1,0) < (1,1)$ and $(0,0) < (0,1) < (1,1)$—satisfies
\begin{equations*}[rL]
  L_{(0,0),(1,1)}(\partial c_a \times c_b) &\simeq (\partial c_{a-1} \times c_{b-1}) \amalg (\partial c_{a-1} \times c_{b-1}),\\
  L_{(0,0),(1,1)}(c_a \times \partial c_b) &\simeq (c_{a-1} \times \partial c_{b-1}) \amalg (c_{a-1} \times \partial c_{b-1}),\\
  L_{(0,0),(1,1)}(\partial c_a \times \partial c_b) &\simeq (\partial c_{a-1} \times \partial c_{b-1}) \amalg (\partial c_{a-1} \times \partial c_{b-1}),\\
  L_{(0,0),(1,1)}(A_{a,b}) &\simeq B_{a-1,b-1} \amalg B_{a-1,b-1}.
\end{equations*}
Substituting these into \lk{lemma.6.6.4}{Lemma\nobreakspace 6.6.4\null }~\lk{section*.627}{\textup{{\textup  {(ii)}}\null }} yields
\[
  A_{a,b}\bigl((0,0),(1,1)\bigr)
  \;\simeq\; A_{a-1,b-1} \mathop{\amalg}_{A_{a-1,b-1} \amalg A_{a-1,b-1}} \bigl(B_{a-1,b-1} \amalg B_{a-1,b-1}\bigr)
  \;\simeq\; B_{a-1,b-1} \mathop{\amalg}_{A_{a-1,b-1}} B_{a-1,b-1},
\]
with $A_{a,b} \to B_{a,b}$ inducing the fold map $\nabla\colon B_{a-1,b-1} \amalg_{A_{a-1,b-1}} B_{a-1,b-1} \to B_{a-1,b-1}$ on the $((0,0),(1,1))$-hom.
Viewing $\Sigma Y$ inside $\Catn{d}^{\mathrm{dir}}(Q)$ on $\{(0,0),(1,1)\}$ (with $(1,0),(0,1)$ adjoined as isolated objects), \lk{lemma.6.6.4}{Lemma\nobreakspace 6.6.4\null }~\lk{section*.627}{\textup{{\textup  {(ii)}}\null }} shows that pushing out $A_{a,b}$ along $\Sigma\nabla$ preserves all homs on non-maximal pairs and replaces $A_{a,b}((0,0),(1,1))$ by $B_{a-1,b-1}$, yielding the pushout square \lk{equation.7.5}{Equation\nobreakspace 7.5\null } by \lk{lemma.6.6.4}{Lemma\nobreakspace 6.6.4\null }~\lk{section*.626}{\textup{{\textup  {(i)}}\null }}.
By construction, $\Sigma B_{a-1,b-1} \to B_{a,b}$ is the counit of $\Sigma \dashv \Hom_{(-)}((0,0),(1,1))$, so composing with $\pr_2\colon c_a \times c_b \to c_b$ (which sends $(0,0) \mapsto 0$, $(1,1) \mapsto 1$, and induces $\pr_2$ on the $((0,0),(1,1))$-hom) gives $\Sigma(\pr_2)$.
Finally, the map $c_{a-1} \times \partial c_{b-1} \to A_{a-1,b-1} \to A_{a,b}((0,0),(1,1))$ is the $((0,0),(1,1))$-hom of $c_a \times \partial c_b \to A_{a,b}$, so its suspension $\Sigma(c_{a-1} \times \partial c_{b-1}) \to A_{a,b}$ factors through $c_a \times \partial c_b \to A_{a,b}$.
\end{proof}

\begin{lemma}[Suspension collapse and groupoid completion of products]
\label{lem:ctot-suspension-collapse}
Let $d \geq 1$.
\begin{enumerate}[label=\textup{(\roman*)}]
  \item\ilb{item:ctot-suspension-collapse-equiv}
  For every $1 \leq k \leq d$ and every $A \in \Catn{d-1}$, the second projection $\pr_2\colon c_k \times \Sigma A \to \Sigma A$ induces an equivalence in $\Catn{d}$:
  \[
    P_k(A) \;:=\; \{-,+\} \mathop{\amalg}_{c_k \times \{-,+\}} (c_k \times \Sigma A)
    \xrightarrow{\ \simeq\ } \Sigma A.
  \]
  \item\ilb{item:ctot-suspension-collapse-products}
  For all $X,Y \in \Catn{d}$, the projections induce an equivalence $\abs{X \times Y} \xrightarrow{\simeq} \abs{X} \times \abs{Y}$ in $\Spa$ (\lk{notation.1.1.31}{Notation\nobreakspace 1.1.31\null }).
\end{enumerate}
\end{lemma}
\begin{proof}[prf:ctot-suspension-collapse]
\emph{Assertion~\lk{section*.758}{\textup{{\textup  {(i)}}\null }}, Step~1: $k = 1$.}
Embed $\Catn{d} \hookrightarrow \Fun((\Delta^{\op})^{d-1}, \CatInf)$ via \lk{lemma.7.3.3}{Lemma\nobreakspace 7.3.3\null }~\lk{section*.745}{\textup{{\textup  {(ii)}}\null }}.
Fix $\mathbf m \in (\Delta^{\op})^{d-1}$, and put $\cX := (N_d(c_1 \times \Sigma A))_{\bullet,\mathbf m} \simeq [1] \times (N_d \Sigma A)_{\bullet,\mathbf m} \in \CatInf$.
By \lk{lemma.4.1.2}{Lemma\nobreakspace 4.1.2\null }~\lk{section*.336}{\textup{{\textup  {(i)}}\null }}, $(N_d \Sigma A)_{\bullet,\mathbf m}$ has objects $\{-,+\}$ with $\Map(-,-) \simeq \Map(+,+) \simeq \ast$, $\Map(+,-) = \varnothing$, and $\Map(-,+) \simeq (N_{d-1} A)_{\mathbf m}$.
We form the pushout $\cP_{\mathbf m} := \{-,+\} \amalg_{[1]\times\{-,+\}} \cX$ in $\CatInf$ in two steps:
\begin{itemize}
  \item First push out along $i_-\colon [1] \times \{-\} \hookrightarrow \cX$ and $u_-\colon [1] \times \{-\} \to \{-\}$ to obtain $\cP^{(1)}_{\mathbf m}$.
  Because $\Map_{\Sigma A}(-,-) \simeq \ast$, the inclusion $i_-$ is fully faithful, so \lk{lemma.7.3.2}{Lemma\nobreakspace 7.3.2\null } applies.
  For $v = (a,-)$, $S_v = y_{[1]}(a)$ has $(u_-)_! S_v \simeq \ast$; for $v = (a,+)$, $S_v \simeq y_{[1]}(a) \times (N_{d-1}A)_{\mathbf m}$ has $(u_-)_! S_v \simeq (N_{d-1}A)_{\mathbf m}$.
  Since there are no morphisms from $(b,+)$ to $[1]\times\{-\}$, we have $((i_-)_! G)(b,+) = \varnothing$ for every $G \in \PSh([1])$.
  Hence \lk{lemma.7.3.2}{Lemma\nobreakspace 7.3.2\null }~\lk{section*.741}{\textup{{\textup  {(ii)}}\null }}--\lk{section*.742}{\textup{{\textup  {(iii)}}\null }} shows that $\cP^{(1)}_{\mathbf m}$ has objects $\{-, (0,+), (1,+)\}$, full subcategory $[1] \times \{+\}$ on $\{(0,+),(1,+)\}$, $\Map_{\cP^{(1)}_{\mathbf m}}(-,-) \simeq \ast$, $\Map_{\cP^{(1)}_{\mathbf m}}((a,+),-) = \varnothing$, and $\Map_{\cP^{(1)}_{\mathbf m}}(-,(a,+)) \simeq (N_{d-1}A)_{\mathbf m}$.
  Under the last equivalences, postcomposition with the arrow $(0,+) \to (1,+)$ is the identity of $(N_{d-1}A)_{\mathbf m}$.
  \item Next push out $\cP^{(1)}_{\mathbf m}$ along the fully faithful inclusion $i_+\colon [1] \times \{+\} \hookrightarrow \cP^{(1)}_{\mathbf m}$ and $u_+\colon [1] \times \{+\} \to \{+\}$ to obtain $\cP_{\mathbf m}$.
  Applying \lk{lemma.7.3.2}{Lemma\nobreakspace 7.3.2\null } to the opposite categories $(\cP^{(1)}_{\mathbf m})^{\op}$ (where $[1]^{\op} \times \{+\}$ has no incoming arrows from $-$, exactly as in the first step) shows that $\cP_{\mathbf m}$ has objects $\{-,+\}$ with $\Map_{\cP_{\mathbf m}}(-,-) \simeq \Map_{\cP_{\mathbf m}}(+,+) \simeq \ast$, $\Map_{\cP_{\mathbf m}}(+,-) = \varnothing$, and $\Map_{\cP_{\mathbf m}}(-,+) \simeq (N_{d-1} A)_{\mathbf m}$.
\end{itemize}
Therefore $\cP_\bullet \in \Fun((\Delta^{\op})^{d-1},\CatInf)$ has constant $0$-level $\{-,+\}$ and mapping objects in $\Catn{d-1}$, so by \lk{lemma.7.3.3}{Lemma\nobreakspace 7.3.3\null }~\lk{section*.745}{\textup{{\textup  {(ii)}}\null }} it already lies in $\Catn{d}$ and computes the pushout $P_1(A)$ in $\Catn{d}$; the induced map $\cP_\bullet \to N_d(\Sigma A)$ is an equivalence at every $\mathbf m$, giving $P_1(A) \xrightarrow{\simeq} \Sigma A$.

\emph{Assertion~\lk{section*.758}{\textup{{\textup  {(i)}}\null }}, Step~2: $2 \leq k \leq d$.}
Factor $c_k \times \{-,+\} \to \{-,+\}$ through $r \times \id_{\{-,+\}}\colon c_k \times \{-,+\} \to c_1 \times \{-,+\}$, where $r = \walkingid^{k-1}\colon c_k = \Sigma c_{k-1} \to \Sigma c_0 = c_1$ (\lk{lemma.4.1.5}{Lemma\nobreakspace 4.1.5\null }), and form the intermediate pushout
\[
  X := (c_1 \times \{-,+\}) \mathop{\amalg}_{c_k \times \{-,+\}} (c_k \times \Sigma A)
  \qquad\text{in }\Catn{d}.
\]
All three terms lie in $\Catn{d}^{\mathrm{dir}}(Q)$ for $Q = \{0 < 1\} \times \{- < +\}$.
Applying \lk{lemma.6.6.4}{Lemma\nobreakspace 6.6.4\null }~\lk{section*.627}{\textup{{\textup  {(ii)}}\null }} shows that $X \in \Catn{d}^{\mathrm{dir}}(Q)$ has $X((0,\epsilon),(1,\epsilon)) \simeq c_0$, $X((a,-),(a,+)) \simeq A$, and—since the proper subdivisions of $(0,-) < (1,+)$ are $(0,-)<(1,-)<(1,+)$ and $(0,-)<(0,+)<(1,+)$—
\begin{equations*}[rL]
  X\bigl((0,-),(1,+)\bigr)
  &\simeq (c_{k-1} \times A) \mathop{\amalg}_{(c_{k-1}\times A) \amalg (A\times c_{k-1})} (A \amalg A) \\
  &\simeq A \mathop{\amalg}_{A \times c_{k-1}} A
  \qquad\text{in }\Catn{d-1},
\end{equations*}
glued along $\pr_1\colon A \times c_{k-1} \to A$ on both sides.
For every $W \in \Catn{d-1}$, the map $(\walkingid^{k-1})^*\colon \Map(c_0, W) \to \Map(c_{k-1}, W)$ is a composite of monomorphisms (\lk{section*.60}{Proposition\nobreakspace 1.1.28\null \nobreakspace\textup{{\textup  {(i)}}\null }}), hence a monomorphism, so $\Map(c_0 \amalg_{c_{k-1}} c_0, W) \simeq \Map(c_0, W) \times_{\Map(c_{k-1}, W)} \Map(c_0, W) \xleftarrow{\simeq} \Map(c_0, W)$.
By Yoneda, $c_0 \amalg_{c_{k-1}} c_0 \xrightarrow{\simeq} c_0$ in $\Catn{d-1}$.
Since $A \times (-)$ preserves pushouts in $\Catn{d-1}$ (\lk{section*.3084}{Proposition\nobreakspace A.3.21\null \nobreakspace\textup{{\textup  {(ii)}}\null }}), it follows that $A \amalg_{A \times c_{k-1}} A \simeq A \times (c_0 \amalg_{c_{k-1}} c_0) \xrightarrow{\simeq} A$.
Hence the canonical map $X \to c_1 \times \Sigma A$ in $\Catn{d}^{\mathrm{dir}}(Q)$ induces equivalences on all hom categories and is therefore an equivalence by \lk{lemma.6.6.4}{Lemma\nobreakspace 6.6.4\null }~\lk{section*.626}{\textup{{\textup  {(i)}}\null }}.
Pasting pushout squares and invoking Step~1 yields
\[
  P_k(A) \;\simeq\; \{-,+\} \mathop{\amalg}_{c_1 \times \{-,+\}} X
  \;\simeq\; P_1(A) \xrightarrow{\ \simeq\ } \Sigma A.
\]

\emph{Assertion~\lk{section*.759}{\textup{{\textup  {(ii)}}\null }}.}
Both $(X,Y) \mapsto \abs{X \times Y}$ and $(X,Y) \mapsto \abs{X} \times \abs{Y}$ preserve small colimits separately in $X,Y \in \Catn{d}$, since cartesian products preserve small colimits in $\Catn{d}$ (\lk{section*.3084}{Proposition\nobreakspace A.3.21\null \nobreakspace\textup{{\textup  {(ii)}}\null }}) and in $\Spa$ (\cite[{Corollary~7.7.3.23, \href{https://kerodon.net/tag/05V5}{Tag\nobreakspace 05V5}}]{Lur18}), and $\abs{-}$ is a left adjoint (\lk{section*.54}{Proposition\nobreakspace 1.1.24\null \nobreakspace\textup{{\textup  {(i)}}\null }}).
Applying \lk{lemma.4.3.36}{Lemma\nobreakspace 4.3.36\null } in each variable reduces the claim to globes $(X,Y) = (c_r, c_s)$ ($0 \leq r,s \leq d$).
If $r = 0$ or $s = 0$, the assertion is immediate since $c_0$ is terminal and $\abs{c_0} \simeq \ast$.
If $r,s \geq 1$, apply $\abs{-}$ to the pushout equivalence $\{-,+\} \amalg_{c_r \times \{-,+\}} (c_r \times c_s) \xrightarrow{\simeq} c_s$ of~\lk{section*.758}{\textup{{\textup  {(i)}}\null }} (for $A = c_{s-1}$): because $\abs{c_r} \simeq \ast$ (\lk{section*.326}{Proposition\nobreakspace 3.5.1\null \nobreakspace\textup{{\textup  {(ii)}}\null }}), the left leg $\abs{c_r \times \{-,+\}} \simeq \abs{c_r} \amalg \abs{c_r} \to \{-,+\}$ is an equivalence, so its cobase change $\abs{c_r \times c_s} \to \abs{c_s} \simeq \ast \simeq \abs{c_r} \times \abs{c_s}$ is also an equivalence.
\end{proof}

\begin{theorem}[Cartesian one-hole linearization]
\label{thm:ctot-cartesian-one-hole}
Let $d \geq 1$, let $H \in \Catn{d}$, and let $q\colon c_d \to H$ be a $d$-cell such that $\Lift_d(H;z,q) \simeq \ast$ for every $d$-cell $z\colon c_d \to H$ (\lk{definition.7.2.1}{Definition\nobreakspace 7.2.1\null }).
For every $D \in \Catn{d}$ and every functor $g\colon D \times c_d \to H$, form the pushout in $\Catn{d}$
\[
  Z_H(D,g) \;:=\; H \mathop{\amalg}_{D \times \partial c_d} (D \times c_d),
\]
equipped with the retraction $r\colon Z_H(D,g) \to H$ induced by $\id_H$ and $g$, and the grading $\delta\colon Z_H(D,g) \to B = \Bdeloop{d}\N$ induced by $0\colon H \to B$ and $D \times c_d \xrightarrow{\pr_2} c_d \xrightarrow{\gamma_d} B$ (where $\gamma_d$ is the unique degree-$1$ $d$-cell of \lk{lemma.2.3.12}{Lemma\nobreakspace 2.3.12\null }).
Then $Z_H(D,g) \in \mathcal C_d(H)$, and its degree-$1$ fibre over $q$ satisfies
\[
  \Phi_{H,q}(D,g)
  \;:=\; \fib_{(q,1)}\Bigl(\Map\bigl(c_d,\, Z_H(D,g)\bigr) \xrightarrow{\ (r_*,\delta_*)\ } \Map(c_d, H) \times \N\Bigr)
  \;\simeq\; \abs{D}.
\]
\end{theorem}
\begin{proof}[prf:ctot-cartesian-one-hole]
We replace the projection $\pr_2\colon D \times c_d \to c_d$ by an arbitrary map $p\colon X \to c_d$, so that the comparison with $H = c_0$ can be tested on globes $X = c_k$.

\emph{Step~1: the top globe.}
We show that every map $c_k \to c_d$ with $0 \leq k \leq d$ other than $\id_{c_d}$ factors through $\partial c_d$, and that the grading $\gamma_d$ satisfies
\begin{equation}\label{eq:ctot-globe-zero-fibre}
  N_d(\partial c_d) \;\simeq\; N_d(c_d) \mathop{\times}_{N_d B} \{0\}.
\end{equation}
The map $N_d(\partial c_d) \to N_d(c_d)$ is a degreewise injection of sets with quotient $\Phi_d$ (\lk{section*.58}{Lemma\nobreakspace 1.1.27\null \nobreakspace\textup{{\textup  {(ii)}}\null }}, \lk{section*.147}{Proposition\nobreakspace 2.3.16\null \nobreakspace\textup{{\textup  {(ii)}}\null }}).
The pointed set $\Phi_d(1^k0^{d-k})$ is a point for $k < d$, and $\Phi_d(1^d)$ has exactly one element besides the basepoint (\lk{definition.2.3.5}{Definition\nobreakspace 2.3.5\null }).
Since evaluation at $1^k0^{d-k}$ computes $\Map(c_k,-)$ (\lk{theorem.A.3.6}{Theorem\nobreakspace A.3.6\null }), every map $c_k \to c_d$ with $k < d$ factors through $\partial c_d$, and exactly one map $c_d \to c_d$ does not.
This map is $\id_{c_d}$, because a factorization of $\id_{c_d}$ through $\partial c_d$ would make $\Map(c_d,\partial c_d) \to \Map(c_d,c_d)$ surjective.

The maps $\Phi_d(\mathbf m) \to (N_d B)_{\mathbf m}$ sending the basepoint to $\mathbf 0$ and $\mathbf s \in \Phi_d^\circ(\mathbf m)$ to $\mathbf e_{\mathbf s}$ are natural in $\mathbf m$, because the operators of $N_d B$ sum over the fibres of the maps $\Phi_d(\vec\alpha)$ (\lk{notation.7.3.4}{Notation\nobreakspace 7.3.4\null }).
The composite $N_d(c_d) \to \Phi_d \to N_d B$ is the nerve of a $d$-cell of $B$ of degree $1$, hence of $\gamma_d$ (\lk{section*.140}{Lemma\nobreakspace 2.3.12\null \nobreakspace\textup{{\textup  {(ii)}}\null }}).
Only the basepoint of $\Phi_d(\mathbf m)$ maps to $\mathbf 0$, which proves \lk{equation.7.6}{Equation\nobreakspace 7.6\null }.

\emph{Step~2: attachments over the globe.}
For $p\colon X \to c_d$ and $h\colon X \to H$ in $\Catn{d}$, put
\[
  X_\partial \;:=\; X \mathop{\times}_{c_d} \partial c_d,
  \qquad
  T_H(X,p,h) \;:=\; H \mathop{\amalg}_{X_\partial} X,
\]
where $X_\partial$ is attached along $h|_{X_\partial}$, with the map $T_H(X,p,h) \to H \times B$ induced by $(\id_H,0)$ and $(h,\gamma_d p)$.
We show that $T_H(X,p,h)$ lies in $\mathcal C_d(H)$ and preserves small colimits in $X$.

Write $i_0^*$ for the pullback of objects over $H \times B$ to degree $0$.
The nerve preserves pullbacks, so \lk{equation.7.6}{Equation\nobreakspace 7.6\null } gives $i_0^*X_\partial \simeq i_0^*X \simeq X_\partial$ for the grading $\gamma_d p$.
Let $W \in (\Catn{d})_{H/\;/H}$.
By the adjunction $i_0^* \dashv (i_0)_*$ (\lk{section*.749}{Lemma\nobreakspace 7.3.5\null \nobreakspace\textup{{\textup  {(ii)}}\null }}) and $i_0^*H \simeq H$,
\[
  \Map_{(\Catn{d})_{H/\;/H}}\bigl(i_0^*T_H(X,p,h),\,W\bigr)
  \;\simeq\;
  \Map_{(\Catn{d})_{H/\;/\,(H\times B)}}\bigl(T_H(X,p,h),\,(i_0)_*N_dW\bigr).
\]
By the definition of $T_H(X,p,h)$ as a pushout, the right-hand side is a fibre of the restriction map
\[
  \Map_{/(H\times B)}\bigl(X,\,(i_0)_*N_dW\bigr)
  \longrightarrow
  \Map_{/(H\times B)}\bigl(X_\partial,\,(i_0)_*N_dW\bigr).
\]
The same adjunction identifies this map with the identity of $\Map_{/H}(X_\partial,W)$, so its fibres are contractible.
Hence $i_0^*T_H(X,p,h)$ is initial in $(\Catn{d})_{H/\;/H}$, which means that $T_H(X,p,h) \in \mathcal C_d(H)$.

Now let $V \in \mathcal C_d(H)$.
Since $i_0^*V \simeq H$, the space $\Map_{/(H\times B)}(X_\partial,V) \simeq \Map_{/H}(X_\partial,i_0^*V)$ is contractible, and the pushout gives
\[
  \Map_{\mathcal C_d(H)}\bigl(T_H(X,p,h),\,V\bigr) \;\simeq\; \Map_{/(H\times B)}(X,V).
\]
The right-hand side carries colimits in $X$ to limits.
For a small colimit $X \simeq \colim_i X_i$, with restrictions $p_i$ and $h_i$ of $p$ and $h$, we therefore have
\begin{equation}\label{eq:ctot-globe-attachment-colimit}
  T_H(X,p,h) \;\simeq\; \colim_i T_H(X_i,p_i,h_i)
  \qquad\text{in }\mathcal C_d(H).
\end{equation}

\emph{Step~3: comparison with the terminal category.}
Write $F_{H,q}\colon \mathcal C_d(H) \to \Spa$ for the degree-$1$ fibre over $q$, which preserves small colimits (\lk{section*.754}{Proposition\nobreakspace 7.3.6\null \nobreakspace\textup{{\textup  {(iii)}}\null }}), and let $\mathbf 1_d\colon c_d \to c_0$ be the unique map.
The maps $H \to c_0$ and $\id_X$ induce a map of pushouts compatible with the retractions and gradings, and hence a natural map
\begin{equation}\label{eq:ctot-globe-terminal-comparison}
  F_{H,q}\bigl(T_H(X,p,h)\bigr) \longrightarrow F_{c_0,\mathbf 1_d}\bigl(T_{c_0}(X,p)\bigr),
\end{equation}
where we omit the unique map $X \to c_0$ from the notation.
We claim that \lk{equation.7.8}{Equation\nobreakspace 7.8\null } is an equivalence for all $X$, $p$ and $h$.
By \lk{equation.7.7}{Equation\nobreakspace 7.7\null } over $H$ and over $c_0$, the objects $X$ for which this holds for all $p$ and $h$ are closed under small colimits.
By weak generation (\lk{section*.3083}{Proposition\nobreakspace A.3.21\null \nobreakspace\textup{{\textup  {(i)}}\null }}), it suffices to treat $X = c_k$ with $0 \leq k \leq d$.
\begin{itemize}
  \item Suppose that $p$ factors through $\partial c_d$.
  Since $\partial c_d \to c_d$ is a monomorphism, $X_\partial \simeq X$.
  Thus $T_H(X,p,h) \simeq H$ and $T_{c_0}(X,p) \simeq c_0$ have degree $0$, and both fibres are empty.
  \item Otherwise $k = d$ and $p = \id_{c_d}$ by Step~1.
  Then $T_H(c_d,\id_{c_d},h) = H[h^+]$, and the first fibre is $\Lift_d(H;h,q) \simeq \ast$ by hypothesis (\lk{definition.7.2.1}{Definition\nobreakspace 7.2.1\null }).
  The category $T_{c_0}(c_d,\id_{c_d}) = c_0 \amalg_{\partial c_d} c_d$ is free on the computad $Y^1_d$ of \lk{lemma.6.3.11}{Lemma\nobreakspace 6.3.11\null }, and its grading counts the $d$-generator (\lk{definition.2.4.15}{Definition\nobreakspace 2.4.15\null }, \lk{lemma.2.4.14}{Lemma\nobreakspace 2.4.14\null }).
  Its $(d-1)$-truncation is $c_0$ (\lk{corollary.2.4.1}{Corollary\nobreakspace 2.4.1\null }), so the sources and targets of its $d$-cells vary in contractible spaces.
  The second fibre is therefore $\operatorname{Cell}(Y^1_d;1^{d-1}_v,1^{d-1}_v;1) \simeq \ast$ (\lk{lemma.6.3.11}{Lemma\nobreakspace 6.3.11\null }).
\end{itemize}
This proves the claim.
For $X = D \times c_d$, $p = \pr_2$ and $h = g$ we have $X_\partial = D \times \partial c_d$ and $T_H(X,p,h) = Z_H(D,g)$.
Hence $Z_H(D,g) \in \mathcal C_d(H)$ and $\Phi_{H,q}(D,g) \simeq \Phi_{c_0,\mathbf 1_d}(D)$.

\emph{Step~4: evaluation of $\Phi_{c_0,\mathbf 1_d}(D) \simeq \abs{D}$.}
The functor $D \mapsto (D \times c_d \xrightarrow{\pr_2} c_d)$ preserves small colimits (\lk{section*.3084}{Proposition\nobreakspace A.3.21\null \nobreakspace\textup{{\textup  {(ii)}}\null }}).
By \lk{equation.7.7}{Equation\nobreakspace 7.7\null } and \lk{section*.754}{Proposition\nobreakspace 7.3.6\null \nobreakspace\textup{{\textup  {(iii)}}\null }}, so does $\Phi_{c_0,\mathbf 1_d}\colon \Catn{d} \to \Spa$.
Moreover $\Phi_{c_0,\mathbf 1_d}(c_0) \simeq \ast$ by the second case of Step~3.
For a space $S$ we have $\iota_{0,d}S \simeq \colim_S c_0$ in $\Catn{d}$ (\lk{section*.54}{Proposition\nobreakspace 1.1.24\null \nobreakspace\textup{{\textup  {(i)}}\null }}), so
\[
  \Phi_{c_0,\mathbf 1_d}(\iota_{0,d}S)
  \;\simeq\; \colim_S \Phi_{c_0,\mathbf 1_d}(c_0)
  \;\simeq\; S.
\]
The groupoid completion unit $\eta_D\colon D \to \iota_{0,d}\abs{D}$ (\lk{notation.1.1.31}{Notation\nobreakspace 1.1.31\null }) induces a natural transformation of colimit-preserving functors $\Catn{d} \to \Spa$,
\[
  \eta_*\colon \Phi_{c_0,\mathbf 1_d}(D) \longrightarrow \Phi_{c_0,\mathbf 1_d}(\iota_{0,d}\abs{D}) \;\simeq\; \abs{D}.
\]
By \lk{lemma.4.3.36}{Lemma\nobreakspace 4.3.36\null }, it suffices to check that $\eta_*$ is an equivalence for $D = c_k$ with $0 \leq k \leq d$.
Since $\abs{c_k} \simeq \ast$ (\lk{section*.55}{Proposition\nobreakspace 1.1.24\null \nobreakspace\textup{{\textup  {(ii)}}\null }}), $\eta_{c_k}$ is the map $c_k \to c_0$, which settles $k = 0$.

Let $1 \leq k \leq d$.
The suspension of $\partial c_{d-1} \to c_{d-1}$ is $\partial c_d \to c_d$ (\lk{lemma.4.1.5}{Lemma\nobreakspace 4.1.5\null }), so \lk{section*.758}{Lemma\nobreakspace 7.3.8\null \nobreakspace\textup{{\textup  {(i)}}\null }} gives equivalences $P_k(\partial c_{d-1}) \xrightarrow{\simeq} \partial c_d$ and $P_k(c_{d-1}) \xrightarrow{\simeq} c_d$.
The map $c_k \times \{-,+\} \to c_0$ factors through $\{-,+\}$, so pasting of pushouts gives
\[
  Z_{c_0}(c_k)
  \;=\; c_0 \mathop{\amalg}_{c_k \times \partial c_d} (c_k \times c_d)
  \;\simeq\; c_0 \mathop{\amalg}_{P_k(\partial c_{d-1})} P_k(c_{d-1})
  \;\xrightarrow{\ \simeq\ }\; c_0 \mathop{\amalg}_{\partial c_d} c_d
  \;=\; Z_{c_0}(c_0).
\]
The composite is the map of $\mathcal C_d(c_0)$ induced by $c_k \to c_0$.
Hence $\eta_*$ is an equivalence for $D = c_k$, and we conclude that $\Phi_{H,q}(D,g) \simeq \Phi_{c_0,\mathbf 1_d}(D) \simeq \abs{D}$.
\end{proof}

\begin{corollary}[Endomorphism insertion linearization]
\label{cor:ctot-endomorphism-one-hole}
Let $d \geq 1$, $H \in \Catn{d}$, and $q\colon c_d \to H$ be as in \lk{theorem.7.3.9}{Theorem\nobreakspace 7.3.9\null }.
Set $B_{d+1} := c_0 \amalg_{\partial c_{d+1}} c_{d+1} \in \Catn{d+1}$ (with unique object $\bullet$ and canonical grading $B_{d+1} \to \Bdeloop{d+1}\N$) and $M_{d+1} := B_{d+1}(\bullet,\bullet) \in \Catn{d}$, equipped with the induced grading $M_{d+1} \to \Hom_{\Bdeloop{d+1}\N}(\bullet,\bullet) \simeq \Bdeloop{d}\N$.
Then for every $D \in \Catn{d}$ and every functor $h\colon D \to H$, the pushout $H \amalg_D (D \times M_{d+1})$ (attached along $D \simeq D \times \{\id_\bullet\} \to D \times M_{d+1}$) belongs to $\mathcal C_d(H)$ and satisfies
\[
  \fib_{(q,1)}\Bigl(\Map\bigl(c_d,\, H \mathop{\amalg}_D (D \times M_{d+1})\bigr) \longrightarrow \Map(c_d, H) \times \N\Bigr)
  \;\simeq\; \abs{D}.
\]
\end{corollary}
\begin{proof}[prf:ctot-endomorphism-one-hole]
First check that $M_{d+1} \in \mathcal C_d(c_0)$.
By \lk{corollary.2.3.24}{Corollary\nobreakspace 2.3.24\null }, $(B_{d+1})_{\leq d} \simeq c_0$, so $(N_{d+1}B_{d+1})_{0,\mathbf 0} \simeq \ast$ and $(N_d M_{d+1})_{\mathbf m} \simeq (N_{d+1} B_{d+1})_{1,\mathbf m}$ (\lk{lemma.4.1.2}{Lemma\nobreakspace 4.1.2\null }~\lk{section*.337}{\textup{{\textup  {(ii)}}\null }}).
Apply \lk{lemma.2.3.21}{Lemma\nobreakspace 2.3.21\null } at $k = n = d+1$ to $B = c_0$ and $E = \ast$.
Under the graded comparison of \lk{theorem.2.3.22}{Theorem\nobreakspace 2.3.22\null } and \lk{section*.185}{Lemma\nobreakspace 2.4.16\null \nobreakspace\textup{{\textup  {(ii)}}\null }}, it identifies the zero fibre of $N_{d+1}(B_{d+1}) \to G_{\N}^{(d+1)}$ with $N_{d+1}(c_0) \simeq \ast$.
Evaluating at $(1,\mathbf m)$ gives $(N_d M_{d+1}) \times_{G_{\N}^{(d)}} \{0\} \simeq N_d(c_0)$, so $M_{d+1} \in \mathcal C_d(c_0)$.

Let $B_d := c_0 \amalg_{\partial c_d} c_d \in \mathcal C_d(c_0)$.
The top $(d+1)$-cell $c_{d+1} \to B_{d+1}$ adjoints under $\Sigma \dashv \Hom$ (\lk{lemma.4.1.2}{Lemma\nobreakspace 4.1.2\null }~\lk{section*.337}{\textup{{\textup  {(ii)}}\null }}, \lk{lemma.4.1.5}{Lemma\nobreakspace 4.1.5\null }) to a map $c_d \to M_{d+1}$ collapsing $\partial c_d$ to $\{\id_\bullet\} \simeq c_0$, hence factoring through a morphism $\theta_d\colon B_d \to M_{d+1}$ in $\mathcal C_d(c_0)$.
We claim that $j^*(\theta_d)\colon j^*(N_d B_d) \to j^*(N_d M_{d+1})$ is an equivalence in $\mathcal E^{\leq 1}_d(c_0)$.
Both sides are equivalent to $\ast$ over every zero array $\mathbf 0$.
Over any unit array $\mathbf e_{\mathbf s} \in (B^{\leq 1})_{\mathbf m}$, iterating the degree-$\leq 1$ Segal condition of $\mathcal E^{\leq 1}_d(c_0)$ in all $d$ coordinates reduces the comparison to $\mathbf m = 1^d$, i.e., to
\[
  (\theta_d)_*\colon \Map(c_d, B_d)_{\deg=1} \longrightarrow \Map(c_d, M_{d+1})_{\deg=1}.
\]
Here $\Map(c_d, B_d)_{\deg=1} \simeq \ast$ by \lk{lemma.6.3.11}{Lemma\nobreakspace 6.3.11\null } at $d$, and $\Map(c_d, M_{d+1})_{\deg=1} \simeq \Map(c_{d+1}, B_{d+1})_{\deg=1} \simeq \ast$ by $\Sigma \dashv \Hom$ and \lk{lemma.6.3.11}{Lemma\nobreakspace 6.3.11\null } at $d+1$.
Hence $j^*(\theta_d)$ is an equivalence.

Now fix $D \in \Catn{d}$ and $h\colon D \to H$.
Put $Z^{\mathrm{cart}} := H \amalg_D (D \times B_d) \simeq H \amalg_{D \times \partial c_d} (D \times c_d)$ (using $D \times (-)$ preserving pushouts, \lk{section*.3084}{Proposition\nobreakspace A.3.21\null \nobreakspace\textup{{\textup  {(ii)}}\null }}) and $Z^{\mathrm{end}} := H \amalg_D (D \times M_{d+1})$.
Since $i_0^*(N_d(D \times M_{d+1})) \simeq N_d(D) \times i_0^*(N_d M_{d+1}) \simeq N_d(D)$, the same adjunction $i_0^* \dashv (i_0)_*$ (\lk{lemma.7.3.5}{Lemma\nobreakspace 7.3.5\null }~\lk{section*.749}{\textup{{\textup  {(ii)}}\null }}) gives $Z^{\mathrm{end}} \in \mathcal C_d(H)$.
Moreover, for every $Y \in \mathcal E^{\leq 1}_d(H)$, the adjunction $j^* \dashv j_*$ (\lk{proposition.7.3.6}{Proposition\nobreakspace 7.3.6\null }~\lk{section*.753}{\textup{{\textup  {(ii)}}\null }}) and the universal property of pushouts yield natural equivalences (for $X \in \{B_d, M_{d+1}\}$)
\begin{equations*}[rL]
  \Map_{\mathcal E^{\leq 1}_d(H)}\Bigl(j^* N_d\bigl(H \mathop{\amalg}_D (D \times X)\bigr),\, Y\Bigr)
  &\simeq \Map_{(\Catn{d})_{H/\;/\,(H \times B)}}\bigl(H \mathop{\amalg}_D (D \times X),\, j_* Y\bigr) \\
  &\simeq \Map_{(\Catn{d})_{D/\;/\,(H \times B)}}\bigl(D \times X,\, j_* Y\bigr) \\
  &\simeq \Map_{(\cX_d)_{N_d(D)/\;/\,(N_d(H) \times B^{\leq 1})}}\bigl(N_d(D) \times j^*(N_d X),\, Y\bigr).
\end{equations*}
Since $j^*(\theta_d)$ is an equivalence, Yoneda in $\mathcal E^{\leq 1}_d(H)$ implies $j^*(N_d Z^{\mathrm{cart}}) \xrightarrow{\simeq} j^*(N_d Z^{\mathrm{end}})$.
Taking the fibre over $(q,1)$ at $1^d$ and applying \lk{theorem.7.3.9}{Theorem\nobreakspace 7.3.9\null } (to $g = h \circ \pr_1\colon D \times c_d \to H$) gives the claimed equivalence with $\abs{D}$.
\end{proof}

\subsubsection{Directed one-hole lifts and the directed totality criterion}
\label{sec:ctot-directed-totality}

\begin{proposition}[Global hom of a one-hole attachment in a poset-directed category]
\label{prop:ctot-directed-one-hole-hom}
Let $n \geq 1$, let $P$ be a finite poset with least element $\mathbf 0$ and greatest element $\mathbf 1$ satisfying $\mathbf 0 < \mathbf 1$, and let $C \in \Catn{n}^{\mathrm{dir}}(P)$ (\lk{definition.6.6.1}{Definition\nobreakspace 6.6.1\null }).
Let $x\colon c_n \to C$ be an $n$-cell with $0$-endpoints $a \leq b$ in $P$ and hom-component $x'\colon c_{n-1} \to C(a,b)$, and put $D := C(\mathbf 0, a) \times C(b, \mathbf 1) \in \Catn{n-1}$.
\begin{enumerate}[label=\textup{(\roman*)}]
  \item\ilb{item:ctot-directed-one-hole-hom-strict}
  If $a < b$, then $C[x^+] \in \Catn{n}^{\mathrm{dir}}(P)$, and there is an equivalence in $\Catn{n-1}$
  \[
    C[x^+](\mathbf 0, \mathbf 1)
    \;\simeq\;
    C(\mathbf 0, \mathbf 1) \mathop{\amalg}_{D \times \partial c_{n-1}} (D \times c_{n-1})
  \]
  (for $n = 1$, $C(\mathbf 0,\mathbf 1) \amalg D$), attached along the restriction to $D \times \partial c_{n-1}$ of the composition map
  \[
    D \times c_{n-1} \longrightarrow C(\mathbf 0,\mathbf 1),
    \qquad (p,s,t) \longmapsto s \circ x'(t) \circ p.
  \]
  This equivalence is compatible with the retraction $r_x\colon C[x^+] \to C$ (given on $D \times c_{n-1}$ by this composition map) and the induced $\Bdeloop{n-1}\N$-grading (sending $C(\mathbf 0,\mathbf 1)$ to $0$ and $D \times c_{n-1} \xrightarrow{\pr_2} c_{n-1} \to \Bdeloop{n-1}\N$; for $n = 1$, $\N$-grading $0$ on $C(\mathbf 0,\mathbf 1)$ and $1$ on $D$).
  \item\ilb{item:ctot-directed-one-hole-hom-loop}
  If $a = b$, put $B_n := c_0 \amalg_{\partial c_n} c_n$, graded by $1$ on the new cell, and $M_n := B_n(\bullet,\bullet) \in \Catn{n-1}$ (for $n = 1$, $M_1 \simeq \N$).
  Then $C[x^+] \simeq C \amalg_{\{a\}} B_n$ has object space $P$, and there is an equivalence in $\Catn{n-1}$
  \[
    C[x^+](\mathbf 0, \mathbf 1)
    \;\simeq\;
    C(\mathbf 0, \mathbf 1) \mathop{\amalg}_D (D \times M_n),
  \]
  compatible with $r_x$ (collapsing $M_n \to c_0$ and composing $D \to C(\mathbf 0,\mathbf 1)$) and the induced $\Bdeloop{n-1}\N$-grading (sending $C(\mathbf 0,\mathbf 1)$ to $0$ and $D \times M_n \xrightarrow{\pr_2} M_n \to \Bdeloop{n-1}\N$).
\end{enumerate}
\end{proposition}
\begin{proof}[prf:ctot-directed-one-hole-hom]
\emph{Assertion~\lk{section*.764}{\textup{{\textup  {(i)}}\null }}.}
Adjoining $P \setminus \{a,b\}$ as isolated objects to $\partial c_n$ and $c_n$ (placed on $\{a < b\} \subseteq P$) defines objects $K_0, K_1 \in \Catn{n}^{\mathrm{dir}}(P)$ with $C' := C[x^+] \simeq C \amalg_{K_0} K_1$.
By \lk{lemma.6.6.4}{Lemma\nobreakspace 6.6.4\null }~\lk{section*.627}{\textup{{\textup  {(ii)}}\null }}, $C' \in \Catn{n}^{\mathrm{dir}}(P)$.
We prove by induction on the interval size $\#\{z \in P : u \leq z \leq v\}$ that for every pair $u < v$ in $P$:
\begin{itemize}
  \item if $[a,b] \not\subseteq [u,v]$, then $C(u,v) \xrightarrow{\simeq} C'(u,v)$;
  \item if $u \leq a < b \leq v$, then setting $D_{u,v} := C(u,a) \times C(b,v)$ we have an equivalence
  \[
    C'(u,v) \;\simeq\; C(u,v) \mathop{\amalg}_{D_{u,v} \times \partial c_{n-1}} (D_{u,v} \times c_{n-1})
  \]
  induced by $C(u,v) \to C'(u,v)$ and composition with $x^+\colon c_{n-1} \to C'(a,b)$.
\end{itemize}
Because $K_0$ and $K_1$ have no composable pairs of strict arrows, $L_{u,v}(K_0) = L_{u,v}(K_1) = \varnothing$ for every $u < v$, so \lk{lemma.6.6.4}{Lemma\nobreakspace 6.6.4\null }~\lk{section*.627}{\textup{{\textup  {(ii)}}\null }} simplifies to
\[
  C'(u,v) \;\simeq\; \bigl(C(u,v) \mathop{\amalg}_{K_0(u,v)} K_1(u,v)\bigr) \mathop{\amalg}_{L_{u,v}(C)} L_{u,v}(C').
\]
If $[a,b] \not\subseteq [u,v]$, then $K_0(u,v) = K_1(u,v) = \varnothing$ and every segment of every proper chain $\sigma \in \mathrm{Ch}^\circ(u,v)$ fails to contain $[a,b]$, so $L_{u,v}(C) \xrightarrow{\simeq} L_{u,v}(C')$ by the induction hypothesis and hence $C(u,v) \xrightarrow{\simeq} C'(u,v)$.
If $(u,v) = (a,b)$, then $K_0(a,b) = \partial c_{n-1}$, $K_1(a,b) = c_{n-1}$, $D_{a,b} \simeq c_0$, and every segment of every $\sigma \in \mathrm{Ch}^\circ(a,b)$ is strictly smaller than $[a,b]$, so $L_{a,b}(C) \xrightarrow{\simeq} L_{a,b}(C')$ and hence $C'(a,b) \simeq C(a,b) \amalg_{\partial c_{n-1}} c_{n-1}$.

Suppose now that $u \leq a < b \leq v$ with $(u,v) \neq (a,b)$, so $K_0(u,v) = K_1(u,v) = \varnothing$ and $C'(u,v) \simeq C(u,v) \amalg_{L_{u,v}(C)} L_{u,v}(C')$.
Recall from \lk{construction.6.6.3}{Construction\nobreakspace 6.6.3\null } that $\mathrm{Ch}^\circ(u,v)$ is ordered by reverse inclusion of vertices ($\sigma \to \tau$ when $\tau \subseteq \sigma$).
Let $\mathcal S \subseteq \mathrm{Ch}^\circ(u,v)$ be the subposet of proper chains $\sigma = (u = z_0 < \cdots < z_r = v)$ ($r \geq 2$) for which some (necessarily unique) consecutive segment $[z_{j-1}, z_j]$ contains $[a,b]$.
Then $\mathcal S$ is a cosieve in $\mathrm{Ch}^\circ(u,v)$: passing to a coarser chain $\tau \subseteq \sigma$ preserves the existence of a segment containing $[a,b]$.
For each $\sigma \in \mathcal S$, put $\rho(\sigma) := \sigma \cup \{a,b\}$, and let $\sigma_{\leq a} := \rho(\sigma) \cap [u,a]$ and $\sigma_{\geq b} := \rho(\sigma) \cap [b,v]$ (singleton chains if $u = a$ or $b = v$).
Since $(u,v) \neq (a,b)$, $\rho(\sigma)$ has at least $3$ vertices and contains $(a < b)$ as a consecutive segment, so $\rho$ defines a retraction $\rho\colon \mathcal S \to \mathcal S_{a,b} := \{\tau \in \mathcal S : a,b \in \tau\}$ with $\rho(\sigma) \to \sigma$ in $\mathcal S$.
Define $G\colon \mathcal S \to \Catn{n-1}$ by $G(\sigma) := F_C(\sigma_{\leq a}) \times F_C(\sigma_{\geq b})$, and extend $G$ by $\varnothing$ to $\widetilde G\colon \mathrm{Ch}^\circ(u,v) \to \Catn{n-1}$ (which is functorial because $\mathcal S$ is a cosieve).
For every $\sigma \in \mathcal S$, functoriality of $F_{C'}$ along $\rho(\sigma) \to \sigma$ and composition with $x^+\colon c_{n-1} \to C'(a,b)$ induce a natural square
\[
  \dg{95}{154.97137pt}{27.44438pt}{27.44438pt}
\]
for every $\sigma \in \mathrm{Ch}^\circ(u,v)$.
This square is a pushout in $\Catn{n-1}$ for every $\sigma \in \mathrm{Ch}^\circ(u,v)$.
For $\sigma \notin \mathcal S$, this holds because $\widetilde G(\sigma) = \varnothing$ and $F_C(\sigma) \xrightarrow{\simeq} F_{C'}(\sigma)$ by the induction hypothesis.
For $\sigma \in \mathcal S$, let $[p,t]$ be the unique segment of $\sigma$ containing $[a,b]$, and let $A$ be the product of the homs of $C$ on the other segments, which agree with those of $C'$ by the induction hypothesis.
The square is the pushout square of the induction hypothesis for $(p,t)$ multiplied by $A$, and $A \times (-)$ preserves pushouts in $\Catn{n-1}$ (\lk{section*.3084}{Proposition\nobreakspace A.3.21\null \nobreakspace\textup{{\textup  {(ii)}}\null }}).
Taking $\colim_{\sigma \in \mathrm{Ch}^\circ(u,v)}$ (and again using \lk{section*.3084}{Proposition\nobreakspace A.3.21\null \nobreakspace\textup{{\textup  {(ii)}}\null }}) gives
\[
  L_{u,v}(C') \;\simeq\; L_{u,v}(C) \mathop{\amalg}_{(\colim_{\mathcal S} G) \times \partial c_{n-1}} \Bigl(\bigl(\colim_{\mathcal S} G\bigr) \times c_{n-1}\Bigr).
\]
Now $G$ factors as $G|_{\mathcal S_{a,b}} \circ \rho$.
For every $\tau \in \mathcal S_{a,b}$, the undercategory $\mathcal S_{\tau/} = \{\sigma \in \mathcal S : \tau \to \rho(\sigma)\} = \{\sigma \in \mathcal S : \sigma \subseteq \tau\}$ has initial object $\tau$, hence contractible nerve; by Quillen's Theorem~A (\lk{section*.3052}{Proposition\nobreakspace A.1.3\null \nobreakspace\textup{{\textup  {(i)}}\null }}), $\rho\colon \mathcal S \to \mathcal S_{a,b}$ is final.
Moreover, the chain $\sigma_0 := \{u,a,b,v\} \in \mathcal S_{a,b}$ (omitting duplicates if $u = a$ or $b = v$) is contained in every $\tau \in \mathcal S_{a,b}$ and is therefore terminal in $\mathcal S_{a,b}$.
Consequently,
\[
  \colim_{\sigma \in \mathcal S} G(\sigma)
  \;\xrightarrow{\ \simeq\ }\; \colim_{\tau \in \mathcal S_{a,b}} G(\tau)
  \;\xrightarrow{\ \simeq\ }\; G(\sigma_0) \;=\; C(u,a) \times C(b,v) \;=\; D_{u,v}.
\]
Pasting with $C'(u,v) \simeq C(u,v) \amalg_{L_{u,v}(C)} L_{u,v}(C')$ completes the induction; taking $(u,v) = (\mathbf 0,\mathbf 1)$ proves~\lk{section*.764}{\textup{{\textup  {(i)}}\null }}, with compatibility with $r_x$ and the grading immediate from functoriality of the construction.

\emph{Assertion~\lk{section*.765}{\textup{{\textup  {(ii)}}\null }}.}
Since $C(a,a) \simeq c_0$ (\lk{definition.6.6.1}{Definition\nobreakspace 6.6.1\null }), $x\colon c_n \to C$ factors uniquely through $\{a\} \hookrightarrow C$, so $C[x^+] \simeq C \amalg_{\{a\}} B_n$ in $\Catn{n}$.
For $n = 1$, $B_1$ is the free category on one loop, so $M_1 \simeq \coprod_{k \geq 0} \ast^{\times k} = \N$ under concatenation, graded by word length.
Let $\cP_\bullet \in \Fun((\Delta^{\op})^{n-1}, \CatInf)$ be the pointwise pushout $N_n(C) \amalg_{\{a\}} N_n(B_n)$ computed via \lk{lemma.7.3.3}{Lemma\nobreakspace 7.3.3\null }~\lk{section*.745}{\textup{{\textup  {(ii)}}\null }}.
At each $\mathbf m \in (\Delta^{\op})^{n-1}$, the inclusion $i\colon \{a\} \hookrightarrow (N_n C)_{\bullet,\mathbf m}$ is fully faithful (because $C(a,a) \simeq c_0$) and $u\colon \{a\} \to (N_n B_n)_{\bullet,\mathbf m}$ is essentially surjective (with unique object $\bullet$ and endomorphism space $(N_{n-1} M_n)_{\mathbf m}$).
Applying \lk{lemma.7.3.2}{Lemma\nobreakspace 7.3.2\null }~\lk{section*.741}{\textup{{\textup  {(ii)}}\null }}--\lk{section*.742}{\textup{{\textup  {(iii)}}\null }} gives that every object of $\cP_{\mathbf m}$ is equivalent to one of $P$ and that the mapping spaces are
\[
  \Map_{\cP_{\mathbf m}}(u,v)
  \;\simeq\;
  (N_{n-1}C(u,v))_{\mathbf m}
  \mathop{\amalg}_{(N_{n-1}(C(u,a)\times C(a,v)))_{\mathbf m}}
  \bigl(N_{n-1}(C(u,a) \times M_n \times C(a,v))\bigr)_{\mathbf m}.
\]
The two maps into $\Map_{\cP_{\mathbf m}}(u,v)$ are induced by $N_n(C) \to \cP_\bullet$ and by composition through $a$, naturally in $\mathbf m$.
In particular, $\Map_{\cP_\bullet}(u,v) = \varnothing$ whenever $u \not\leq v$, so distinct elements of $P$ are not equivalent in $\cP_{\mathbf m}$.
The endomorphism space of $u \neq a$ is a point, and the endomorphisms of $a$ are those of $\bullet$ in $(N_n B_n)_{\bullet,\mathbf m}$.
The latter category is complete (\lk{lemma.7.3.3}{Lemma\nobreakspace 7.3.3\null }) with contractible object space (\lk{corollary.2.3.24}{Corollary\nobreakspace 2.3.24\null }), so its space of units at $\bullet$ is contractible.
Hence $\cP_{\mathbf m}$ has object space $P$.

Moreover, $\Map_{\cP_\bullet}(u,v)$ already lies in $\Catn{n-1} \hookrightarrow \Fun((\Delta^{\op})^{n-1},\allowbreak\Spa)$ except possibly when $u < a < v$ (since for $u = a$ or $v = a$ or $a \notin [u,v]$ the pushout collapses to $N_{n-1}$ of $M_n$, $C(u,a) \times M_n$, $M_n \times C(a,v)$, or $C(u,v)$).

Now regard $\cP_\bullet$ in $\Fun(\Delta^{\op},\allowbreak \Fun((\Delta^{\op})^{n-1},\allowbreak \Spa))$ and apply the reflective localization $\mathbb L_{n-1}\colon \Fun((\Delta^{\op})^{n-1},\allowbreak \Spa) \to \Catn{n-1}$ (left adjoint to $N_{n-1}$, \lk{theorem.A.3.6}{Theorem\nobreakspace A.3.6\null }) levelwise in outer simplicial degree $m \geq 0$, setting $\mathcal Z_m := \mathbb L_{n-1}(\cP_m) \in \Catn{n-1}$.
For every $m \geq 0$, because $\cP_{\mathbf m} \in \CatInf$ has discrete object space $P$,
\[
  \cP_m \;\simeq\; \coprod_{u_0 \leq u_1 \leq \cdots \leq u_m \text{ in } P} \prod_{j=1}^m \Map_{\cP_\bullet}(u_{j-1}, u_j)
  \qquad\text{in }\Fun\bigl((\Delta^{\op})^{n-1}, \Spa\bigr).
\]
In each chain $u_0 \leq \cdots \leq u_m$ in $P$, \emph{at most one} index $j \in \{1,\ldots,m\}$ can satisfy $u_{j-1} < a < u_j$ (since $a < u_j \leq u_{k-1}$ for all $k > j$).
Thus in each summand product, at most one factor fails to lie in $\Catn{n-1}$, and that factor is a pushout $Q = N_{n-1} X_1 \amalg_{N_{n-1} X_0} N_{n-1} X_2$ of objects of $\Catn{n-1}$.
For any $A \in \Catn{n-1}$, because $N_{n-1}(A) \times (-)$ preserves pushouts in $\Fun((\Delta^{\op})^{n-1},\Spa)$, $\mathbb L_{n-1}$ preserves pushouts with $\mathbb L_{n-1} N_{n-1} \simeq \id$, and $A \times (-)$ preserves pushouts in $\Catn{n-1}$ (\lk{section*.3084}{Proposition\nobreakspace A.3.21\null \nobreakspace\textup{{\textup  {(ii)}}\null }}), we obtain
\[
  \mathbb L_{n-1}\bigl(N_{n-1}(A) \times Q\bigr)
  \;\simeq\; (A \times X_1) \mathop{\amalg}_{A \times X_0} (A \times X_2)
  \;\simeq\; A \times \mathbb L_{n-1}(Q).
\]
Since $\mathbb L_{n-1}$ also preserves coproducts, it follows that $\mathcal Z_0 \simeq P$ and
\[
  \mathcal Z_m \;\simeq\; \coprod_{u_0 \leq \cdots \leq u_m} \prod_{j=1}^m \mathcal Z(u_{j-1}, u_j),
  \qquad
  \mathcal Z(u,v) := \mathbb L_{n-1}\bigl(\Map_{\cP_\bullet}(u,v)\bigr) \in \Catn{n-1}.
\]
In particular, $\mathcal Z_\bullet \in \Fun(\Delta^{\op}, \Catn{n-1})$ satisfies the outer Segal condition, with $\mathcal Z(\mathbf 0, \mathbf 1) \simeq C(\mathbf 0, \mathbf 1) \amalg_D (D \times M_n)$ in $\Catn{n-1}$.

To verify that $\mathcal Z_\bullet$ lies in the essential image of $N_n^{\mathrm{out}}\colon \Catn{n} \hookrightarrow \Fun(\Delta^{\op}, \Catn{n-1})$ (\lk{theorem.A.3.6}{Theorem\nobreakspace A.3.6\null }, \lk{definition.1.1.13}{Definition\nobreakspace 1.1.13\null }), it remains to check that the simplicial space $m \mapsto (\mathcal Z_m)_{0^{n-1}}$ is complete.
Its $0$-level is the discrete set $P$.
No $1$-cell from $u$ to $v$ with $u < v$ can be invertible because $\mathcal Z(v,u) = \varnothing$.
For $u = v \neq a$, $\mathcal Z(u,u) = C(u,u) \simeq c_0$.
For $u = v = a$, $\mathcal Z(a,a) = M_n$ has $0$-cells $(N_{n-1} M_n)_{0^{n-1}} = \Map_{\Catn{n}}(c_1, B_n)$, which is $\ast$ when $n \geq 2$ (\lk{corollary.2.3.24}{Corollary\nobreakspace 2.3.24\null }) and the additive monoid $\N$, with unit submonoid $\{0\}$, when $n = 1$ (\lk{lemma.2.3.9}{Lemma\nobreakspace 2.3.9\null }).
Hence every invertible $1$-cell of $(\mathcal Z_\bullet)_{0^{n-1}}$ is an identity, so $\mathcal Z_\bullet \simeq N_n^{\mathrm{out}}(\mathcal Z)$ for a unique $\mathcal Z \in \Catn{n}$.

Finally, for every $W \in \Catn{n}$, adjunction $\mathbb L_{n-1} \dashv N_{n-1}$ and the defining pushout property of $\cP_\bullet$ in $\Fun((\Delta^{\op})^{n-1}, \CatInf)$ (\lk{lemma.7.3.3}{Lemma\nobreakspace 7.3.3\null }) yield natural equivalences
\begin{equations*}[rL]
  \Map_{\Catn{n}}(\mathcal Z, W)
  &\simeq \Map_{\Fun(\Delta^{\op}, \Catn{n-1})}\bigl(\mathbb L_{n-1} \circ \cP_\bullet,\, N_n^{\mathrm{out}} W\bigr) \\
  &\simeq \Map_{\Fun(\Delta^{\op} \times (\Delta^{\op})^{n-1}, \Spa)}(\cP_\bullet,\, N_n W) \\
  &\simeq \Map_{\Fun((\Delta^{\op})^{n-1}, \CatInf)}(\cP_\bullet,\, N_n W) \\
  &\simeq \Map_{\Catn{n}}(C, W) \mathop{\times}_{\Map_{\Catn{n}}(\{a\}, W)} \Map_{\Catn{n}}(B_n, W).
\end{equations*}
By Yoneda, $\mathcal Z \simeq C \amalg_{\{a\}} B_n \simeq C[x^+]$ in $\Catn{n}$.
Reading off the $(\mathbf 0,\mathbf 1)$-hom gives~\lk{section*.765}{\textup{{\textup  {(ii)}}\null }}, with the retraction and grading identifications immediate from the universal property.
\end{proof}

\begin{theorem}[Directed totality criterion]
\label{thm:ctot-directed-totality}
Let $n \geq 1$, let $P$ be a finite poset with least element $\mathbf 0$ and greatest element $\mathbf 1$, let $C \in \Catn{n}^{\mathrm{dir}}(P)$ (\lk{definition.6.6.1}{Definition\nobreakspace 6.6.1\null }), and let $q\colon c_n \to C$ be an $n$-cell with $0$-endpoints $(\mathbf 0,\mathbf 1)$ and hom-component $q'\colon c_{n-1} \to C(\mathbf 0,\mathbf 1)$.
Then $\Lift_n(C;x,q) \simeq \ast$ for every $n$-cell $x\colon c_n \to C$ (\lk{definition.7.2.1}{Definition\nobreakspace 7.2.1\null }) if and only if:
\begin{enumerate}[label=\textup{(\arabic*)}]
  \item\ilb{item:ctot-directed-totality-hom}
  $\Lift_{n-1}(C(\mathbf 0,\mathbf 1); z, q') \simeq \ast$ for every $(n-1)$-cell $z\colon c_{n-1} \to C(\mathbf 0,\mathbf 1)$; and
  \item\ilb{item:ctot-directed-totality-prefix-suffix}
  $\abs{C(\mathbf 0, u)} \simeq \ast$ and $\abs{C(u, \mathbf 1)} \simeq \ast$ for every $u \in P$.
\end{enumerate}
\end{theorem}
\begin{proof}[prf:ctot-directed-totality]
If $\mathbf 0 = \mathbf 1$, then $P = \{\mathbf 0\}$ and $C \simeq c_0$.
All homs of $C$ are then terminal, which gives~\lk{section*.768}{\textup{{\textup  {(2)}}\null }}.
The space $\Lift_n(C;x,q)$ is contractible by \lk{lemma.6.3.11}{Lemma\nobreakspace 6.3.11\null }.
The same lemma gives~\lk{section*.767}{\textup{{\textup  {(1)}}\null }} for $n \geq 2$, and $\Lift_0(\ast;\ast,\ast) \simeq \ast$ gives it for $n = 1$ (\lk{definition.7.2.1}{Definition\nobreakspace 7.2.1\null }).
Assume from now on that $\mathbf 0 < \mathbf 1$.

For any $n$-cell $x\colon c_n \to C$, the object space of $C[x^+]$ is $P$ (\lk{proposition.7.3.11}{Proposition\nobreakspace 7.3.11\null }), and $q$ has $0$-endpoints $(\mathbf 0,\mathbf 1)$.
Taking fibres of
\[
  \bigl((r_x)_*,\deg_{x^+}\bigr)\colon \Map(c_n, C[x^+]) \longrightarrow \Map(c_n, C) \times \N
\]
first over the $0$-endpoints $(\mathbf 0,\mathbf 1) \in P \times P$ and then over $(q',1)$ identifies
\begin{equation}\label{eq:ctot-lift-hom-reduction}
  \Lift_n(C; x, q)
  \;\simeq\;
  \fib_{(q',1)}\Bigl(\Map\bigl(c_{n-1},\, C[x^+](\mathbf 0,\mathbf 1)\bigr) \longrightarrow \Map\bigl(c_{n-1},\, C(\mathbf 0,\mathbf 1)\bigr) \times \N\Bigr).
\end{equation}
Notice also that for $n = 1$, a space $S \in \Catn{0} = \Spa$ has $\Lift_0(S; z, q') = \fib_{q'}(\ast \xrightarrow{z} S) \simeq \Omega_{z,q'} S$, so condition~\lk{section*.767}{\textup{{\textup  {(1)}}\null }} at $n = 1$ holds if and only if $C(\mathbf 0,\mathbf 1) \simeq \ast$.

\emph{Sufficiency.}
Assume~\lk{section*.767}{\textup{{\textup  {(1)}}\null }} and~\lk{section*.768}{\textup{{\textup  {(2)}}\null }}, and let $x\colon c_n \to C$ have $0$-endpoints $a \leq b$ in $P$.
Put $D := C(\mathbf 0, a) \times C(b, \mathbf 1) \in \Catn{n-1}$.
If $n = 1$, then $C(\mathbf 0,\mathbf 1) \simeq \ast$ and $D \simeq \ast \times \ast \simeq \ast$; by \lk{proposition.7.3.11}{Proposition\nobreakspace 7.3.11\null } and \lk{equation.7.9}{Equation\nobreakspace 7.9\null }, the degree-$1$ part of $C[x^+](\mathbf 0,\mathbf 1)$ is $D$ (both when $a < b$ and when $a = b$, since $M_1 = \N$), so $\Lift_1(C; x, q) \simeq \fib_{q'}(D \to C(\mathbf 0,\mathbf 1)) \simeq \ast$.
If $n \geq 2$, then \lk{proposition.7.3.11}{Proposition\nobreakspace 7.3.11\null } and \lk{equation.7.9}{Equation\nobreakspace 7.9\null }, combined with \lk{theorem.7.3.9}{Theorem\nobreakspace 7.3.9\null } (when $a < b$) or \lk{corollary.7.3.10}{Corollary\nobreakspace 7.3.10\null } (when $a = b$) for $H = C(\mathbf 0,\mathbf 1)$ and $q'$, give
\[
  \Lift_n(C; x, q) \;\simeq\; \abs{D} \;\simeq\; \abs{C(\mathbf 0, a)} \times \abs{C(b, \mathbf 1)} \;\simeq\; \ast,
\]
using \lk{lemma.7.3.8}{Lemma\nobreakspace 7.3.8\null }~\lk{section*.759}{\textup{{\textup  {(ii)}}\null }} and~\lk{section*.768}{\textup{{\textup  {(2)}}\null }}.

\emph{Necessity.}
Assume $\Lift_n(C; x, q) \simeq \ast$ for every $x\colon c_n \to C$.
For any $(n-1)$-cell $z\colon c_{n-1} \to C(\mathbf 0,\mathbf 1)$, let $x\colon c_n \to C$ be its adjoint with $0$-endpoints $a = \mathbf 0 < \mathbf 1 = b$.
Then $D = C(\mathbf 0,\mathbf 0) \times C(\mathbf 1,\mathbf 1) \simeq c_0$, so \lk{proposition.7.3.11}{Proposition\nobreakspace 7.3.11\null }~\lk{section*.764}{\textup{{\textup  {(i)}}\null }} gives $C[x^+](\mathbf 0,\mathbf 1) \simeq C(\mathbf 0,\mathbf 1)[z^+]$ and \lk{equation.7.9}{Equation\nobreakspace 7.9\null } yields $\Lift_{n-1}(C(\mathbf 0,\mathbf 1); z, q') \simeq \Lift_n(C; x, q) \simeq \ast$, proving~\lk{section*.767}{\textup{{\textup  {(1)}}\null }}.
Now let $u \in P$, and let $x := \walkingid^n_u\colon c_n \to \{u\} \hookrightarrow C$ be the identity $n$-cell at $u$ ($a = b = u$).
Using~\lk{section*.767}{\textup{{\textup  {(1)}}\null }} (which we have just established), \lk{proposition.7.3.11}{Proposition\nobreakspace 7.3.11\null }~\lk{section*.765}{\textup{{\textup  {(ii)}}\null }}, \lk{equation.7.9}{Equation\nobreakspace 7.9\null }, \lk{corollary.7.3.10}{Corollary\nobreakspace 7.3.10\null } (for $n \geq 2$, or directly for $n = 1$), and \lk{lemma.7.3.8}{Lemma\nobreakspace 7.3.8\null }~\lk{section*.759}{\textup{{\textup  {(ii)}}\null }}, we obtain
\[
  \ast \;\simeq\; \Lift_n(C; \walkingid^n_u, q)
  \;\simeq\; \abs{C(\mathbf 0, u) \times C(u, \mathbf 1)}
  \;\simeq\; \abs{C(\mathbf 0, u)} \times \abs{C(u, \mathbf 1)}.
\]
Since a product of spaces is contractible if and only if both factors are contractible, $\abs{C(\mathbf 0, u)} \simeq \ast$ and $\abs{C(u, \mathbf 1)} \simeq \ast$, proving~\lk{section*.768}{\textup{{\textup  {(2)}}\null }}.
\end{proof}

\subsection{Globular totality and the embedding of \texorpdfstring{$\Theta_n$}{Theta\_n}}
\label{sec:mocc-globular-totality}

\begin{lemma}[Finite products of $\Theta_d$-objects are directed]
\label{lem:mocc-product-theta-directed}
Let $d\geq1$, let $r\geq0$, and for each $1\leq\nu\leq r$ let $T_\nu=[m_\nu](T_{\nu,1},\dots,T_{\nu,m_\nu})\in\Theta_d\hookrightarrow\Catn{d}$ (\lk{definition.5.3.9}{Definition\nobreakspace 5.3.9\null }, \lk{proposition.A.3.17}{Proposition\nobreakspace A.3.17\null }, \lk{proposition.A.3.18}{Proposition\nobreakspace A.3.18\null }).
Set $C:=\prod_{\nu=1}^r T_\nu\in\Catn{d}$ and $\Pi:=\prod_{\nu=1}^r[m_\nu]$ with least element $\mathbf 0=(0,\dots,0)$ and greatest element $\mathbf 1=(m_1,\dots,m_r)$.
Then:
\begin{enumerate}[label=\textup{(\roman*)}]
  \item\ilb{item:mocc-product-theta-directed-poset}
    Equipped with the product of the maps from the discrete spaces of vertices of the $T_\nu$, $C$ belongs to $\Catn{d}^{\mathrm{dir}}(\Pi)$ (\lk{definition.6.6.1}{Definition\nobreakspace 6.6.1\null }).
  \item\ilb{item:mocc-product-theta-directed-homs}
    For all $u,v\in\Pi$,
    \[
      C(u,v)\;\simeq\;
      \begin{cases}
        \displaystyle\prod_{\nu=1}^r\prod_{u_\nu<s\leq v_\nu}T_{\nu,s} & \textnormal{if }u\leq v,\\
        \varnothing & \textnormal{if }u\not\leq v
      \end{cases}
      \qquad\textnormal{in }\Catn{d-1}
    \]
    (with empty products equal to $\{\bullet\}$).
    Moreover, the product mark $q_C=(q_{T_1},\dots,q_{T_r})\colon c_d\to C$ (\lk{proposition.5.3.13}{Proposition\nobreakspace 5.3.13\null }) has $0$-endpoints $(\mathbf 0,\mathbf 1)$ and hom-component $q'_C\colon c_{d-1}\to C(\mathbf 0,\mathbf 1)$ equal to the product mark $(q_{T_{\nu,s}})_{\nu,s}$.
\end{enumerate}
\end{lemma}
\begin{proof}[prf:mocc-product-theta-directed]
We first treat a single factor $T=[m](T_1,\dots,T_m)\in\Theta_d$ ($r=1$).
By full faithfulness of $\Theta_d\hookrightarrow\Catn{d}$ (\lk{proposition.A.3.17}{Proposition\nobreakspace A.3.17\null }, \lk{proposition.A.3.18}{Proposition\nobreakspace A.3.18\null }), $(N_d T)_{0,\dots,0}\simeq\Map_{\Catn{d}}(c_0,T)\simeq\Hom_{\Theta_d}([0](),T)=[m]$.
For every $u,v\in[m]$ and every $V\in\Theta_{d-1}$, the suspension $\Sigma V$ in $(\Catn{d})_{\partial c_1/}$ agrees with the strict suspension $[1](V)\in\Theta_d$ (\lk{lemma.4.1.5}{Lemma\nobreakspace 4.1.5\null }, \lk{proposition.A.3.18}{Proposition\nobreakspace A.3.18\null }, \lk{lemma.5.3.8}{Lemma\nobreakspace 5.3.8\null }).
By the adjunction $\Sigma\dashv\Hom_{(-)}(-,+)$ (\lk{section*.337}{Lemma\nobreakspace 4.1.2\null \nobreakspace\textup{{\textup  {(ii)}}\null }}) and the definition of morphisms in $\Theta_d=\Delta\wr\Theta_{d-1}$ (\lk{definition.5.3.9}{Definition\nobreakspace 5.3.9\null }), the $\Theta_{d-1}$-nerve of $T(u,v)\in\Catn{d-1}$ evaluates at $V\in\Theta_{d-1}$ to
\begin{equations*}[rL]
  \bigl(N_{\Theta_{d-1}}T(u,v)\bigr)(V)
  &\;\simeq\;\Map_{\Catn{d-1}}\bigl(V,\Hom_T(u,v)\bigr)
   \;\simeq\;\Map_{(\Catn{d})_{\partial c_1/}}\bigl(\Sigma V,(T,u,v)\bigr)\\
  &\;\simeq\;\Hom_{\Theta_d}\bigl([1](V),[m](T_1,\dots,T_m)\bigr)_{(u,v)}
   \;\simeq\;
   \begin{cases}
     \displaystyle\prod_{u<s\leq v}\Hom_{\Theta_{d-1}}(V,T_s) & \text{if }u\leq v,\\
     \varnothing & \text{if }u>v,
   \end{cases}
\end{equations*}
naturally in $V\in\Theta_{d-1}^{\op}$.
Since $N_{\Theta_{d-1}}\colon\Catn{d-1}\hookrightarrow\Seg(\Theta_{d-1})$ is fully faithful and preserves products (\lk{proposition.A.3.17}{Proposition\nobreakspace A.3.17\null }), this yields $T(u,v)\simeq\prod_{u<s\leq v}T_s$ for $u\leq v$ (hence $T(u,u)\simeq\{\bullet\}$) and $T(u,v)=\varnothing$ for $u>v$.
In particular, $T\in\Catn{d}^{\mathrm{dir}}([m])$.
At $V=c_{d-1}$, the unique $\Theta_d$-active mark $q_T\colon c_d=[1](c_{d-1})\actto[m](T_1,\dots,T_m)$ (\lk{proposition.5.3.13}{Proposition\nobreakspace 5.3.13\null }) has $\phi(0)=0$, $\phi(1)=m$, and components $f_{1,s}=q_{T_s}$ ($1\leq s\leq m$), so its $0$-endpoints are $(0,m)$ and its hom-component is $q'_T=(q_{T_1},\dots,q_{T_m})\colon c_{d-1}\to T(0,m)$.

For a general finite product $C=\prod_{\nu=1}^r T_\nu$, both $N_d$ (\lk{theorem.A.3.6}{Theorem\nobreakspace A.3.6\null }) and the right adjoint $\Hom_{(-)}(-,+)$ (\lk{section*.337}{Lemma\nobreakspace 4.1.2\null \nobreakspace\textup{{\textup  {(ii)}}\null }}) preserve finite products (and in $\Catn{d-1}$, a product with an empty factor is empty because $N_{d-1}$ preserves products).
Thus $(N_d C)_{0,\dots,0}\simeq\prod_{\nu=1}^r[m_\nu]=\Pi$, and $C(u,v)\simeq\prod_{\nu=1}^r T_\nu(u_\nu,v_\nu)$ gives the displayed formula of~\lk{section*.771}{\textup{{\textup  {(ii)}}\null }}, showing $C(u,u)\simeq\{\bullet\}$ for all $u\in\Pi$ and $C(u,v)=\varnothing$ whenever $u\not\leq v$, so $C\in\Catn{d}^{\mathrm{dir}}(\Pi)$.
The identification of the $0$-endpoints and hom-component of $q_C=(q_{T_1},\dots,q_{T_r})$ follows coordinatewise from the single-factor case.
\end{proof}

\begin{lemma}[One-hole lift spaces of products of $\Theta_d$-objects are contractible]
\label{lem:mocc-product-theta-hole}
Let $d\geq0$, let $r\geq0$, let $T_1,\dots,T_r\in\Theta_d$, and put $C:=\prod_{\nu=1}^r T_\nu\in\Catn{d}$ with product mark $q_C:=(q_{T_1},\dots,q_{T_r})\colon c_d\to C$ (\lk{proposition.5.3.13}{Proposition\nobreakspace 5.3.13\null }).
Then for every $d$-cell $x\colon c_d\to C$, the one-hole lift space $\Lift_d(C;x,q_C)$ is contractible.
\end{lemma}
\begin{proof}[prf:mocc-product-theta-hole]
We induct on $d$, simultaneously over all finite products.
When $d=0$, the product is a point and the degree-$1$ part of the attachment $C\amalg\ast$ consists of the new point.
Thus every lift space is contractible.

Let $d\geq1$ and assume the claim in dimension $d-1$.
By \lk{lemma.7.3.13}{Lemma\nobreakspace 7.3.13\null }, the product is directed over its finite poset of vertices $\Pi$ and the hom-component of $q_C$ is the product mark on $C(\mathbf 0,\mathbf 1)$.
The induction hypothesis gives contractibility of the one-hole lifts into that global hom.
For each $u\in\Pi$, the two homs $C(\mathbf 0,u)$ and $C(u,\mathbf 1)$ are also products of $\Theta_{d-1}$-objects.
Each factor has contractible groupoid completion (\lk{proposition.5.3.13}{Proposition\nobreakspace 5.3.13\null }, \lk{section*.326}{Proposition\nobreakspace 3.5.1\null \nobreakspace\textup{{\textup  {(ii)}}\null }}).
The products therefore have contractible groupoid completion (\lk{section*.759}{Lemma\nobreakspace 7.3.8\null \nobreakspace\textup{{\textup  {(ii)}}\null }}, and $\Catn{0}=\Spa$ when $d=1$).
The two conditions of \lk{theorem.7.3.12}{Theorem\nobreakspace 7.3.12\null } hold, so all the required lift spaces are contractible.
\end{proof}

\begin{proposition}[Globular totality and the full embedding $\Theta_n\hookrightarrow\Mol_n^+$]
\label{prop:mocc-globular-molecules}
For every $n\geq0$:
\begin{enumerate}[label=\textup{(\roman*)}]
  \item\ilb{item:mocc-globular-molecules-total} Every globular $n$-molecule $Y$ is total (\lk{definition.7.3.1}{Definition\nobreakspace 7.3.1\null }).
  \item\ilb{item:mocc-globular-molecules-mapping-spaces} For every $P\in\Mol_n^+$ and every globular $n$-molecule $Y\in\cG_n^+$ (\lk{notation.7.1.40}{Notation\nobreakspace 7.1.40\null }), realization $\rho_n\colon\Mol_n^+\to\Catn{n}$ induces an equivalence
  \[
    \Map_{\Mol_n^+}(P,Y)\;\xrightarrow{\ \simeq\ }\;\Map_{\Catn{n}}(P,Y).
  \]
  \item\ilb{item:mocc-globular-molecules-part-full-molecular-category} Realization $\rho_n$ induces an equivalence $\cG_n^+\xrightarrow{\simeq}\Theta_n$ matching active and inert classes.
\end{enumerate}
\end{proposition}
\begin{proof}[prf:mocc-globular-molecules]
For $n=0$, $\Mol_0^+=\Mol_0\simeq\{\bullet\}\simeq\Theta_0$ (\lk{lemma.3.1.18}{Lemma\nobreakspace 3.1.18\null }; \lk{convention.7.1.47}{Convention\nobreakspace 7.1.47\null }), so every assertion holds.
Assume now that $n\geq1$.

\emph{Assertion~\lk{section*.774}{\textup{{\textup  {(i)}}\null }}.}
Let $Y$ be a globular $n$-molecule.
By \lk{proposition.5.3.13}{Proposition\nobreakspace 5.3.13\null }, $(Y,q_Y)$ identifies with an object of $\Theta_n$.
For every $x\colon c_n\to Y$, \lk{corollary.7.2.4}{Corollary\nobreakspace 7.2.4\null } and \lk{lemma.7.3.14}{Lemma\nobreakspace 7.3.14\null } (at $r=1$) give $\fib_x(\mu_Y)\simeq\Lift_n(Y;x,q_Y)\simeq\ast$; hence $\mu_Y$ is an equivalence.

\emph{Assertion~\lk{section*.775}{\textup{{\textup  {(ii)}}\null }}.}
For every $P\in\Mol_n^+$ and every $Y\in\cG_n^+$, since $\mu_Y$ is an equivalence by~\lk{section*.774}{\textup{{\textup  {(i)}}\null }}, the cartesian square of \lk{proposition.7.1.45}{Proposition\nobreakspace 7.1.45\null } yields $\Map_{\Mol_n^+}(P,Y)\xrightarrow{\simeq}\Map_{\Catn{n}}(P,Y)$.

\emph{Assertion~\lk{section*.776}{\textup{{\textup  {(iii)}}\null }}.}
Restricting $P$ to $\cG_n^+$ in~\lk{section*.775}{\textup{{\textup  {(ii)}}\null }} and invoking \lk{proposition.5.3.13}{Proposition\nobreakspace 5.3.13\null } and \lk{lemma.5.3.15}{Lemma\nobreakspace 5.3.15\null } yields an equivalence $\cG_n^+\xrightarrow{\simeq}\Theta_n$ matching both active and inert classes.
\end{proof}

\begin{corollary}[Gray cylinders on globes are total]
\label{cor:ctot-cylinders-total}
For every $i \geq 0$, the Gray cylinder $(c_i \otimes^{\mathrm{Cam}}c_1, t_{i,1})$ (\lk{lemma.4.3.21}{Lemma\nobreakspace 4.3.21\null }) is a total $(i+1)$-molecule (\lk{definition.7.3.1}{Definition\nobreakspace 7.3.1\null }).
\end{corollary}
\begin{proof}[prf:ctot-cylinders-total]
Write $\otimes:=\otimes^{\mathrm{Cam}}$, $I:=c_1$ and $E:=\partial c_1$ (\lk{notation.4.3.17}{Notation\nobreakspace 4.3.17\null }).
We argue by induction on $i$.
For $i=0$, the unit law and the attaching square of \lk{lemma.4.3.19}{Lemma\nobreakspace 4.3.19\null } identify $(c_0\otimes I,t_{0,1})$ with the globular molecule $(c_1,\id_{c_1})$, which is total (\lk{section*.774}{Proposition\nobreakspace 7.3.15\null \nobreakspace\textup{{\textup  {(i)}}\null }}).

Now suppose that $(H,t_{i,1})$ is total, where $H:=c_i\otimes I$, and put $C:=c_{i+1}\otimes I\simeq\Sigma c_i\otimes I$ (\lk{lemma.4.1.5}{Lemma\nobreakspace 4.1.5\null }).
All colimits below may be formed in $\Catn{i+2}$ (\lk{lemma.4.3.20}{Lemma\nobreakspace 4.3.20\null }, \lk{section*.374}{Lemma\nobreakspace 4.3.7\null \nobreakspace\textup{{\textup  {(ii)}}\null }}, \lk{proposition.4.3.6}{Proposition\nobreakspace 4.3.6\null }).

\emph{Step~1: the five-term formula over a poset.}
By \lk{lemma.4.3.15}{Lemma\nobreakspace 4.3.15\null }, $C\simeq W\amalg_SD$ with
\[
  W:=(I\vee\Sigma c_i)\mathop{\amalg}_E(\Sigma c_i\vee I),
  \qquad
  S:=\Sigma(c_i\otimes E),
  \qquad
  D:=\Sigma H.
\]
Let $P:=\{-<+\}\times\{0<1\}$, with elements
\[
  a:=(-,0),\qquad u:=(-,1),\qquad v:=(+,0),\qquad b:=(+,1).
\]
Thus $a<u<b$ and $a<v<b$, while $u$ and $v$ are incomparable.
The two wedges are glued at their outer endpoints $a$ and $b$, so $W$ is obtained by gluing two copies of $I$ and two copies of $\Sigma c_i$ at the four vertices:
\[
  W\;\simeq\;(\Sigma c_i\otimes E)\mathop{\amalg}_{E\otimes E}(E\otimes I)
\]
(\lk{proposition.A.8.7}{Proposition\nobreakspace A.8.7\null }).
A suspension $\Sigma A$ has terminal endomorphisms, hom $A$ from $-$ to $+$ and empty hom from $+$ to $-$ (\lk{lemma.4.1.2}{Lemma\nobreakspace 4.1.2\null }), and the nerve of a coproduct is the levelwise coproduct (\lk{theorem.A.3.6}{Theorem\nobreakspace A.3.6\null }, \lk{definition.1.1.13}{Definition\nobreakspace 1.1.13\null }).
The three terms of this pushout are therefore directed over $P$ (\lk{definition.6.6.1}{Definition\nobreakspace 6.6.1\null }).

\emph{Step~2: the homs of $W$.}
By \lk{section*.627}{Lemma\nobreakspace 6.6.4\null \nobreakspace\textup{{\textup  {(ii)}}\null }}, $W$ is directed over $P$, with
\[
  W(a,u)\simeq W(v,b)\simeq c_0,
  \qquad
  W(a,v)\simeq W(u,b)\simeq c_i.
\]
In the three terms of the pushout, the hom from $a$ to $b$ is empty and there are no composable strict arrows.
The formula at $(a,b)$ therefore reduces to composition through $u$ and through $v$:
\[
  c_i\amalg c_i
  \;\simeq\;
  \bigl(W(a,u)\times W(u,b)\bigr)\amalg\bigl(W(a,v)\times W(v,b)\bigr)
  \xrightarrow{\ \simeq\ }W(a,b).
\]
The map $S\to W$ restricts to the whiskerings $w^-_{c_i}$ and $w^+_{c_i}$ over the two points of $E$.
The first composes through $u$ and the second through $v$ (\lk{lemma.4.3.15}{Lemma\nobreakspace 4.3.15\null }), so $S(a,b)\simeq c_i\otimes E\simeq c_i\amalg c_i\to W(a,b)$ is an equivalence.

\emph{Step~3: the homs of $C$.}
Adjoining $J:=\{u,v\}$ to $S$ and $D$ as isolated objects gives
\[
  C\;\simeq\;W\mathop{\amalg}_{S\amalg J}(D\amalg J),
\]
a pushout of categories directed over $P$.
In $S\amalg J$ and $D\amalg J$, the only nonempty homs between distinct objects are those from $a$ to $b$.
By \lk{section*.627}{Lemma\nobreakspace 6.6.4\null \nobreakspace\textup{{\textup  {(ii)}}\null }}, $C$ is directed over $P$ and $W(x,y)\xrightarrow{\simeq}C(x,y)$ for every other pair $x<y$.
Hence $L_{a,b}(W)\xrightarrow{\simeq}L_{a,b}(C)$, and the formula at $(a,b)$ and Step~2 give
\[
  H=D(a,b)\xrightarrow{\ \simeq\ }W(a,b)\mathop{\amalg}_{S(a,b)}D(a,b)\xrightarrow{\ \simeq\ }C(a,b).
\]
The composite is induced by the inclusion $\kappa_{c_i}\colon\Sigma H\to C$ of \lk{lemma.4.3.18}{Lemma\nobreakspace 4.3.18\null }.

\emph{Step~4: totality.}
By \lk{lemma.4.3.19}{Lemma\nobreakspace 4.3.19\null } and \lk{lemma.4.3.18}{Lemma\nobreakspace 4.3.18\null }, $t_{i+1,1}\simeq\kappa_{c_i}\circ\Sigma(t_{i,1})$.
Thus $t_{i+1,1}$ has $0$-endpoints $(a,b)$, and its hom-component corresponds to $t_{i,1}$ under $H\simeq C(a,b)$.
Both marked cylinders are atoms (\lk{lemma.4.3.21}{Lemma\nobreakspace 4.3.21\null }), hence molecules (\lk{definition.3.3.1}{Definition\nobreakspace 3.3.1\null }).
A molecule of positive dimension is total if and only if the one-hole lift spaces of its mark are contractible (\lk{definition.7.3.1}{Definition\nobreakspace 7.3.1\null }, \lk{section*.690}{Corollary\nobreakspace 7.2.4\null \nobreakspace\textup{{\textup  {(ii)}}\null }}), so the induction hypothesis is condition~\lk{section*.767}{\textup{{\textup  {(1)}}\null }} of \lk{theorem.7.3.12}{Theorem\nobreakspace 7.3.12\null } for $C$.
For every $x\in P$, the homs $C(a,x)$ and $C(x,b)$ are equivalent to $c_0$, $c_i$ or $H$.
Their groupoid completions are contractible (\lk{section*.55}{Proposition\nobreakspace 1.1.24\null \nobreakspace\textup{{\textup  {(ii)}}\null }}, \lk{section*.326}{Proposition\nobreakspace 3.5.1\null \nobreakspace\textup{{\textup  {(ii)}}\null }}), which is condition~\lk{section*.768}{\textup{{\textup  {(2)}}\null }}.
By \lk{theorem.7.3.12}{Theorem\nobreakspace 7.3.12\null }, $(C,t_{i+1,1})$ is total.
\end{proof}

\begin{corollary}[One-dimensional molecules with occurrences recover $\Delta$]
\label{cor:mocc-one-molecules-delta}
In dimension~$1$, realization induces an equivalence $\rho_1\colon\Mol_1^+\xrightarrow{\simeq}\Delta$ identifying $(\Mol_1^+)^{\Act}\simeq\Delta^{\Act}$ and $(\Mol_1^+)^{\Inert}\simeq\Delta^{\Inert}$.
\end{corollary}
\begin{proof}[prf:mocc-one-molecules-delta]
By \lk{corollary.3.3.21}{Corollary\nobreakspace 3.3.21\null }, every $1$-molecule is globular, so $\Mol_1^+=\cG_1^+$.
Applying \lk{section*.776}{Proposition\nobreakspace 7.3.15\null \nobreakspace\textup{{\textup  {(iii)}}\null }} at $n=1$ gives $\rho_1\colon\Mol_1^+\xrightarrow{\simeq}\Theta_1=\Delta$ matching active and inert classes.
\end{proof}

\begin{proposition}[Globular mapping spaces into stacked globes]
\label{prop:mocc-cut-lemma-decoupled}
Let $n\geq1$, let $0\leq i<n$, and set $W:=c_n\amalg_{c_i}c_n\in\Theta_n$.
For $P=c_n$ (with $k:=n$) and for $P=(\walkingid^{n-i})^*c_i$ (with $k:=i$), realization $\rho_n$ induces equivalences of $0$-truncated spaces
\[
  \Map_{\Mol_n^+}(P,W)\xrightarrow{\ \simeq\ }\Map_{\Catn{n}}(P,W)\;\simeq\;\Hom_{\Theta_n}(P,W),
\]
and on inert components, equivalences
\[
  \Map_{(\Mol_n^+)^{\Inert}}(P,W)\xrightarrow{\ \simeq\ }\Map_{\Catn{n}}^{\Inert}(P,W)\xleftarrow{\ \simeq\ }\Map_{\Cpd_n}\bigl(\Gen(P),\Gen(W)\bigr)\xrightarrow{\ \simeq\ }\Gen_k(W).
\]
\end{proposition}
\begin{proof}[prf:mocc-cut-lemma-decoupled]
Both $P$ and $W=c_n\circ_i c_n$ are globular $n$-molecules (\lk{definition.5.3.10}{Definition\nobreakspace 5.3.10\null }, \lk{proposition.5.3.13}{Proposition\nobreakspace 5.3.13\null }).
By \lk{section*.776}{Proposition\nobreakspace 7.3.15\null \nobreakspace\textup{{\textup  {(iii)}}\null }}, $\rho_n$ restricts to an equivalence $\cG_n^+\xrightarrow{\simeq}\Theta_n$ matching active and inert classes, so $\Map_{\Mol_n^+}(P,W)\xrightarrow{\simeq}\Map_{\Catn{n}}(P,W)\simeq\Hom_{\Theta_n}(P,W)$ is $0$-truncated (\lk{proposition.A.3.18}{Proposition\nobreakspace A.3.18\null }, \lk{proposition.A.3.17}{Proposition\nobreakspace A.3.17\null }) and restricts on inert components to $\Map_{(\Mol_n^+)^{\Inert}}(P,W)\xrightarrow{\simeq}\Map_{\Catn{n}}^{\Inert}(P,W)$.
By \lk{theorem.2.6.2}{Theorem\nobreakspace 2.6.2\null }, $\Free$ induces the equivalence $\Map_{\Cpd_n}(\Gen(P),\Gen(W))\xrightarrow{\simeq}\Map_{\Catn{n}}^{\Inert}(P,W)$.
Since $W=c_n\amalg_{c_i}c_n$ has $\Gen(W)\simeq\Gen(c_n)\amalg_{\Gen(c_i)}\Gen(c_n)$ (\lk{lemma.2.1.9}{Lemma\nobreakspace 2.1.9\null }, \lk{lemma.2.1.7}{Lemma\nobreakspace 2.1.7\null }), every generator in $\Gen_n(W)$ has atomic support $c_n$ and every generator in $\Gen_i(W)$ has atomic support $c_i$ (\lk{corollary.2.6.11}{Corollary\nobreakspace 2.6.11\null }, \lk{section*.102}{Lemma\nobreakspace 1.3.5\null \nobreakspace\textup{{\textup  {(ii)}}\null }}), so evaluation at the unique $k$-generator of $P$ induces the equivalence $\Map_{\Cpd_n}(\Gen(P),\Gen(W))\xrightarrow{\simeq}\Gen_k(W)$ (\lk{proposition.3.3.4}{Proposition\nobreakspace 3.3.4\null }, \lk{theorem.3.3.12}{Theorem\nobreakspace 3.3.12\null }).
\end{proof}

\section{The nerve theorem on \texorpdfstring{$\Mol_n^+$}{Mol\_n\^{}+}}
\label{sec:mocc-nerve}

Since $\rho_n\colon\Mol_n^+\to\Catn{n}$ (\lk{construction.7.1.44}{Construction\nobreakspace 7.1.44\null }) sends every object to an $n$-molecule, it factors through the full subcategory $\underline{\Mol}_n\hookrightarrow\Catn{n}$ (\lk{definition.5.1.1}{Definition\nobreakspace 5.1.1\null }).
We denote the corestriction again by $\rho_n\colon\Mol_n^+\to\underline{\Mol}_n$.
We now compare Segal presheaves on $\Mol_n^+$ with those on $\underline{\Mol}_n$ (\lk{theorem.5.4.1}{Theorem\nobreakspace 5.4.1\null }) via $\rho_n^*$.

\begin{construction}[Binary composite cocones in $\Mol_n^+$]
\label{con:mocc-binary-composite-cocones}
Let $n\geq0$, and let $T=Q\circ_i P$ be a binary composite of $n$-molecules along an $i$-molecule $R$ ($0\leq i<n$).
Write $W:=c_n\amalg_{c_i}c_n\in\Theta_n$ for the stacked globe.
Under the equivalence $\cG_n^+\xrightarrow{\simeq}\Theta_n$ (\lk{section*.776}{Proposition\nobreakspace 7.3.15\null \nobreakspace\textup{{\textup  {(iii)}}\null }}), the inert span $c_n\leftarrowtail c_i\inertto c_n$ in $W$ defines an inert span in $\Mol_n^+$.
Let $p$, $q$, $r$ be the marks of $P$, $Q$, $R$, and let $s\colon R\inertto P$ and $t\colon R\inertto Q$ be the boundary maps.
The identifications $p\sigma_i^+\simeq sr$ and $q\sigma_i^-\simeq tr$ (\lk{section*.277}{Theorem\nobreakspace 3.2.3\null \nobreakspace\textup{{\textup  {(iii)}}\null }}) define a map $h:=p\amalg_rq\colon W\to T$ under $c_n$ (\lk{definition.3.2.4}{Definition\nobreakspace 3.2.4\null }), that is, an active morphism $h\colon W\actto T$ in $\Mol_n^+$.
Applying functorial inert images $\im_T$ (\lk{lemma.1.3.3}{Lemma\nobreakspace 1.3.3\null }) to the postcomposition of $c_n\leftarrowtail c_i\inertto c_n$ with $h$ produces a commutative inert square
\[
  \dg{96}{62.34537pt}{26.41678pt}{26.41678pt}
\]
in $\Mol_n^+$, called the \emph{binary composite cocone} of $T=Q\circ_i P$.
\end{construction}

\begin{definition}[Segal presheaves on $\Mol_n^+$]
\label{def:mocc-plus-segal}
Let $n\geq0$.
A presheaf $G\in\PSh(\Mol_n^+)$ is a \emph{Segal presheaf} if it carries every binary composite cocone (\lk{construction.7.4.1}{Construction\nobreakspace 7.4.1\null }) of a binary composite $Q\circ_i P$ along $R$ ($0\leq i<n$) to a pullback square
\[
  G(Q\circ_i P)\xrightarrow{\ \simeq\ }G(P)\mathop{\times}_{G(R)}G(Q).
\]
Write $\Seg(\Mol_n^+)\hookrightarrow\PSh(\Mol_n^+)$ for the full subcategory of Segal presheaves.
\end{definition}

\begin{lemma}[Atomic Segal characterization on $\Mol_n^+$]
\label{lem:mocc-higher-atomic-segal}
Let $n\geq0$, and write $a\colon\Atom_n\hookrightarrow(\Mol_n^+)^{\Inert}$ for the full inclusion (\lk{definition.7.2.39}{Definition\nobreakspace 7.2.39\null }), $j\colon(\Mol_n^+)^{\Inert}\to\Mol_n^+$ for the wide inert inclusion, and $b:=j\circ a\colon\Atom_n\to\Mol_n^+$.
For every $G\in\PSh(\Mol_n^+)$, the following are equivalent:
\begin{enumerate}[label=\textup{(\roman*)}]
  \item\ilb{item:mocc-higher-atomic-segal-molecular-condition} $G\in\Seg(\Mol_n^+)$;
  \item\ilb{item:mocc-higher-atomic-segal-inert-right-kan-extension-condition} the unit $j^*G\to a_*b^*G$ is an equivalence in $\PSh((\Mol_n^+)^{\Inert})$;
  \item\ilb{item:mocc-higher-atomic-segal-reconstruction-occurrences} for every $P\in\Mol_n^+$, the map $G(P)\to\lim_{A\in(\Atom_n)_{/P}^{\op}}G(A)$ induced by restriction along inert morphisms $A\inertto P$ is an equivalence.
\end{enumerate}
\end{lemma}
\begin{proof}[prf:mocc-higher-atomic-segal]
Assertions~\lk{section*.782}{\textup{{\textup  {(ii)}}\null }} and~\lk{section*.783}{\textup{{\textup  {(iii)}}\null }} are equivalent by pointwise right Kan extension along $a$.
For every $K\in\Cpd_n\simeq\PSh(\Atom_n)$ and every $P\in\Mol_n^+$, \lk{corollary.7.2.40}{Corollary\nobreakspace 7.2.40\null } and \lk{theorem.3.3.12}{Theorem\nobreakspace 3.3.12\null } give
\[
  (a_*K)(P)\;\simeq\;\lim_{(\Atom_n)_{/\Gen(P)}^{\op}}K(A)\;\simeq\;\Map_{\Cpd_n}\bigl(\Gen(P),K\bigr)\;=\;K(P),
\]
naturally in inert arrows of $P$.
The functor $\rho_n$ carries the binary composite cocone of $T=Q\circ_i P$ (\lk{construction.7.4.1}{Construction\nobreakspace 7.4.1\null }) to the defining pushout square $P\amalg_R Q\xrightarrow{\simeq}T$ (\lk{section*.277}{Theorem\nobreakspace 3.2.3\null \nobreakspace\textup{{\textup  {(iii)}}\null }}).
Indeed, $\rho_n$ lies in $\CatInf^{\mathrm{OFS}}$ (\lk{construction.7.1.44}{Construction\nobreakspace 7.1.44\null }), so it commutes with functorial inert images (\lk{lemma.1.3.3}{Lemma\nobreakspace 1.3.3\null }, \lk{section*.88}{Proposition\nobreakspace 1.2.15\null \nobreakspace\textup{{\textup  {(vi)}}\null }}), and the legs of $c_n\amalg_{c_i}c_n\actto T$ factor actively through the marks of $P$, $R$, and $Q$ followed by their inert inclusions into $T$.
Since $\Gen(Q\circ_i P)\simeq\Gen(P)\amalg_{\Gen(R)}\Gen(Q)$ (\lk{section*.277}{Theorem\nobreakspace 3.2.3\null \nobreakspace\textup{{\textup  {(iii)}}\null }}), $a_*K$ therefore carries every binary composite cocone to a pullback, giving \lk{section*.782}{\textup{{\textup  {(ii)}}\null }}$\Rightarrow$\lk{section*.781}{\textup{{\textup  {(i)}}\null }}.

Conversely, assume $G\in\Seg(\Mol_n^+)$ and put $K:=b^*G\in\Cpd_n$.
We prove by outer induction on $0\leq k\leq n$ and inner induction along \lk{theorem.3.3.7}{Theorem\nobreakspace 3.3.7\null } on $P\in\Mol_k$ (viewed in $\Mol_n^+$ via $(\walkingid^{n-k})^*$) that $G(P)\to(a_*K)(P)$ is an equivalence.
At $k=0$, $P\simeq c_0\in\Atom_n$ (\lk{lemma.3.1.18}{Lemma\nobreakspace 3.1.18\null }), where full faithfulness of $a$ (\lk{definition.7.2.39}{Definition\nobreakspace 7.2.39\null }) applies.
For $k\geq1$, $k$-atoms follow from full faithfulness of $a$, identity extensions $\walkingid^*Q$ follow from $k-1$, and binary composites $Q_2\circ_i Q_1$ along $R\in\Mol_i$ follow because both $G$ and $a_*K$ carry the binary composite cocone to a pullback square.
\end{proof}

\begin{definition}[The algebraic pattern $\cO_n$]
\label{def:mocc-plus-pattern}
For $n\geq0$, write $\cO_n:=(\Mol_n^+)^{\op}$ for the algebraic pattern (\lk{notation.5.1.11}{Notation\nobreakspace 5.1.11\null }) whose inert--active factorization system $(\Inert^{\op},\Act^{\op})$ is opposite to that of \lk{theorem.7.1.41}{Theorem\nobreakspace 7.1.41\null } (for $n=0$, \lk{convention.7.1.47}{Convention\nobreakspace 7.1.47\null }) and whose full subcategory of elementary objects is $\Atom_n^{\op}$ (\lk{definition.7.2.39}{Definition\nobreakspace 7.2.39\null }).
\end{definition}

\begin{corollary}[Segal spaces for $\cO_n$]
\label{cor:mocc-plus-segal-pattern}
For every $n\geq0$, we have $\Seg(\Mol_n^+)=\Seg_{\cO_n}(\Spa)$ as full subcategories of $\PSh(\Mol_n^+)=\Fun(\cO_n,\Spa)$.
\end{corollary}
\begin{proof}[prf:mocc-plus-segal-pattern]
For every $P\in\cO_n$, the slice $(\cO_n^{\mathrm{el}})_{P/}$ is $((\Atom_n)_{/P})^{\op}$, so the equivalence \lk{section*.781}{\textup{{\textup  {(i)}}\null }}$\Leftrightarrow$\lk{section*.783}{\textup{{\textup  {(iii)}}\null }} of \lk{lemma.7.4.3}{Lemma\nobreakspace 7.4.3\null } identifies $\Seg(\Mol_n^+)$ with $\Seg_{\cO_n}(\Spa)$ (\lk{definition.7.4.4}{Definition\nobreakspace 7.4.4\null }).
\end{proof}

\begin{definition}[Segal morphisms and unique active lifting]
\label{def:mocc-segal-pattern-morphisms}
Let $f\colon\cO\to\cP$ be a morphism of algebraic patterns.
\begin{enumerate}[label=\textup{(\arabic*)}]
  \item\ilb{item:mocc-segal-pattern-morphisms-patterns} Call $f$ a \emph{Segal morphism} if restriction $f^*\colon\Fun(\cP,\Spa)\to\Fun(\cO,\Spa)$ carries $\Seg_{\cP}(\Spa)$ into $\Seg_{\cO}(\Spa)$ (\cite[{Definition~4.2 and Lemma~4.5}]{CH21}).
  \item\ilb{item:mocc-segal-pattern-morphisms-strong-iso} Call $f$ \emph{strong Segal}, respectively \emph{iso-Segal}, if for every $O\in\cO$ the functor
  \[
    f^{\mathrm{el}}_{O/}\colon\cO^{\mathrm{el}}_{O/}\longrightarrow\cP^{\mathrm{el}}_{f(O)/}
  \]
  is coinitial, respectively an equivalence (\cite[{Definition~3.1.12}]{BHS25}).
  \item\ilb{item:mocc-segal-pattern-morphisms-unique-lifting-active} Say that $f$ has \emph{unique lifting of active morphisms} if for every $O\in\cO$ the induced map
  \[
    (\cO^{\Act}_{/O})^{\simeq}\longrightarrow(\cP^{\Act}_{/f(O)})^{\simeq}
  \]
  is an equivalence (\cite[{Definition~6.1}]{CH21}).
\end{enumerate}
\end{definition}

\begin{theorem}[Nerve theorem on $\Mol_n^+$]
\label{thm:mocc-nerve}
Let $n\geq0$, with realization functor $\rho_n\colon\Mol_n^+\to\underline{\Mol}_n$ (\lk{construction.7.1.44}{Construction\nobreakspace 7.1.44\null }).
Restriction along $\rho_n$ and right Kan extension along $\rho_n^{\op}$ define an adjoint equivalence of $\infty$-categories
\[
  \rho_n^*\colon\Seg(\underline{\Mol}_n)\;\rightleftarrows\;\Seg(\Mol_n^+)\colon(\rho_n^{\op})_*.
\]
\end{theorem}
\begin{proof}[prf:mocc-nerve]
For $n=0$, both categories are terminal and $\rho_0$ is an equivalence (\lk{convention.7.1.47}{Convention\nobreakspace 7.1.47\null }, \lk{lemma.3.1.18}{Lemma\nobreakspace 3.1.18\null }).
Assume that $n\geq1$.
Put $\cO_n:=(\Mol_n^+)^{\op}$ (\lk{definition.7.4.4}{Definition\nobreakspace 7.4.4\null }) and $\cP_n:=\underline{\Mol}_n^{\op}$ (\lk{proposition.5.1.19}{Proposition\nobreakspace 5.1.19\null }).
By \lk{construction.7.1.44}{Construction\nobreakspace 7.1.44\null } and \lk{definition.7.2.39}{Definition\nobreakspace 7.2.39\null }, $f:=\rho_n^{\op}\colon\cO_n\to\cP_n$ is a morphism of algebraic patterns such that:
\begin{enumerate}[label=\textup{(\alph*)}]
  \item $f$ is iso-Segal (hence strong Segal), because $f^{\mathrm{el}}_{P/}\colon((\Atom_n)_{/P})^{\op}\xrightarrow{\simeq}((\Atom_n)_{/\Gen(P)})^{\op}$ is an equivalence for every $P\in\Mol_n^+$ (\lk{corollary.7.2.40}{Corollary\nobreakspace 7.2.40\null });
  \item $f^{\mathrm{el}}\colon\Atom_n^{\op}\xrightarrow{\simeq}\Atom_n^{\op}$ is an equivalence (\lk{definition.7.2.39}{Definition\nobreakspace 7.2.39\null }, \lk{section*.431}{Lemma\nobreakspace 5.1.2\null \nobreakspace\textup{{\textup  {(iv)}}\null }});
  \item $f$ has unique lifting of active morphisms.
  Indeed, for every $(P,m_P)\in\Mol_n^+$, forgetting the mark gives equivalences
  \[
    (\cO_n^{\Act})_{/(P,m_P)}
    \;\simeq\;\bigl((\Mol_n)_{(P,m_P)/}\bigr)^{\op}
    \;\xrightarrow{\ \simeq\ }\;\Mol(P)^{\op}
    \;\simeq\;(\cP_n^{\Act})_{/P}
  \]
  whose composite is induced by $f$ (\lk{theorem.7.1.41}{Theorem\nobreakspace 7.1.41\null }, \lk{lemma.3.2.1}{Lemma\nobreakspace 3.2.1\null }, \lk{section*.428}{Lemma\nobreakspace 5.1.2\null \nobreakspace\textup{{\textup  {(i)}}\null }}).
  Passing to cores gives \lk{section*.788}{Definition\nobreakspace 7.4.6\null \nobreakspace\textup{{\textup  {(3)}}\null }}.
\end{enumerate}
By \lk{corollary.7.4.5}{Corollary\nobreakspace 7.4.5\null } and \lk{proposition.A.6.8}{Proposition\nobreakspace A.6.8\null }, $\rho_n^*=f^*\colon\Seg(\underline{\Mol}_n)\rightleftarrows\Seg(\Mol_n^+)\colon f_*$ is an adjoint equivalence.
\end{proof}

\begin{corollary}[Monadicity on $\Mol_n^+$]
\label{cor:mocc-nerve-monadicity}
For every $n\geq0$, restriction along $\rho_n$ yields equivalences of $\infty$-categories
\[
  \Seg(\Mol_n^+)\;\simeq\;\Seg(\underline{\Mol}_n)\;\simeq\;\Alg_{\Tmon{n}}(\Cpd_n)\;\simeq\;\Seg(\Theta_n),
\]
under which restriction $(-)|_{\Atom_n}\colon\Seg(\Mol_n^+)\to\Cpd_n$ is monadic with left adjoint $K\mapsto\rho_n^*\Map_{\Catn{n}}(-,\Free K)$.
\end{corollary}
\begin{proof}[prf:mocc-nerve-monadicity]
Restriction along $\rho_n$ commutes with restriction to $\Cpd_n\simeq\PSh(\Atom_n)$ (\lk{definition.7.2.39}{Definition\nobreakspace 7.2.39\null }).
Combining \lk{theorem.7.4.7}{Theorem\nobreakspace 7.4.7\null } with \lk{theorem.5.4.1}{Theorem\nobreakspace 5.4.1\null } and \lk{proposition.5.1.19}{Proposition\nobreakspace 5.1.19\null } yields the displayed equivalences and identifies the left adjoint of $(-)|_{\Atom_n}$.
\end{proof}

\begin{corollary}[Univalence criterion on $\Mol_n^+$]
\label{cor:mocc-nerve-univalence}
For every $n\geq0$, a Segal presheaf $G\in\Seg(\Mol_n^+)$ is equivalent to the nerve $\rho_n^*\Map_{\Catn{n}}(-,\cC)$ of an $(\infty,n)$-category $\cC\in\Catn{n}$ if and only if its restriction along $\Theta_n\hookrightarrow\Mol_n^+$ (\lk{section*.776}{Proposition\nobreakspace 7.3.15\null \nobreakspace\textup{{\textup  {(iii)}}\null }}) is a complete Segal $\Theta_n$-space.
\end{corollary}
\begin{proof}[prf:mocc-nerve-univalence]
Under $\rho_n^*\colon\Seg(\underline{\Mol}_n)\xrightarrow{\simeq}\Seg(\Mol_n^+)$ (\lk{theorem.7.4.7}{Theorem\nobreakspace 7.4.7\null }), restriction along $\Theta_n\hookrightarrow\Mol_n^+$ agrees with restriction along $\Theta_n\hookrightarrow\underline{\Mol}_n$ (\lk{section*.776}{Proposition\nobreakspace 7.3.15\null \nobreakspace\textup{{\textup  {(iii)}}\null }}).
The claim therefore follows from \lk{theorem.5.4.1}{Theorem\nobreakspace 5.4.1\null }.
\end{proof}

\begin{corollary}[Segalification of representables on $\Mol_n^+$]
\label{cor:mocc-nerve-segalification}
For every $n\geq0$ and every $P\in\Mol_n^+$, the map $\yo(P)\to\rho_n^*\Map_{\Catn{n}}(-,P)$ induced by $\rho_n$ exhibits an equivalence in $\Seg(\Mol_n^+)$,
\[
  \Lseg_{\Mol_n^+}\bigl(\yo(P)\bigr)\xrightarrow{\ \simeq\ }\rho_n^*\Map_{\Catn{n}}(-,P).
\]
\end{corollary}
\begin{proof}[prf:mocc-nerve-segalification]
Let $P\in\Mol_n^+$ and $G\simeq\rho_n^*\widetilde G\in\Seg(\Mol_n^+)$ (\lk{theorem.7.4.7}{Theorem\nobreakspace 7.4.7\null }).
Since $y_{\underline{\Mol}_n}(P)=\Map_{\Catn{n}}(-,P)|_{\underline{\Mol}_n^{\op}}$ lies in $\Seg(\underline{\Mol}_n)$ (\lk{proposition.5.1.8}{Proposition\nobreakspace 5.1.8\null }), \lk{theorem.7.4.7}{Theorem\nobreakspace 7.4.7\null } places $\rho_n^*\Map_{\Catn{n}}(-,P)$ in $\Seg(\Mol_n^+)$.
Precomposition with the map $\yo(P)\to\rho_n^*\Map_{\Catn{n}}(-,P)$ induced by $\rho_n$ factors through the equivalences
\begin{equations*}[rL]
  \Map_{\Seg(\Mol_n^+)}\bigl(\rho_n^*\Map_{\Catn{n}}(-,P),\rho_n^*\widetilde G\bigr)
  &\;\simeq\;\Map_{\Seg(\underline{\Mol}_n)}\bigl(y_{\underline{\Mol}_n}(P),\widetilde G\bigr)\\
  &\;\simeq\;\widetilde G(P)\;\simeq\;\Map_{\PSh(\Mol_n^+)}\bigl(\yo(P),\rho_n^*\widetilde G\bigr).
\end{equations*}
By the Yoneda lemma, the induced map $\Lseg_{\Mol_n^+}(\yo(P))\to\rho_n^*\Map_{\Catn{n}}(-,P)$ is an equivalence.
\end{proof}

\begin{proposition}[Extendability of $\cO_n$]
\label{prop:mocc-extendable-pattern}
For every $n\geq0$, the algebraic pattern $\cO_n$ (\lk{definition.7.4.4}{Definition\nobreakspace 7.4.4\null }) is slim and extendable, with associated polynomial monad $\Tmon{n}$ on $\Cpd_n\simeq\PSh(\Atom_n)$.
\end{proposition}
\begin{proof}[prf:mocc-extendable-pattern]
Every $P\in\Mol_n^+$ carries its active mark $c_n\actto P$ from $c_n\in\Atom_n$, that is, an active morphism $P\actto c_n$ in $\cO_n$ to an elementary object, so $\cO_n$ is slim (\lk{section*.441}{Definition\nobreakspace 5.1.12\null \nobreakspace\textup{{\textup  {(2)}}\null }}).
Let $i_{\cO_n}\colon\Atom_n^{\op}\hookrightarrow\cO_n^{\Inert}$ be the full elementary inclusion and $j_{\cO_n}\colon\cO_n^{\Inert}\to\cO_n$ the wide inert inclusion.
Every object of $\Seg_{\cO_n^{\Inert}}(\Spa)$ has the form $i_{\cO_n,*}K$ for $K\in\Cpd_n\simeq\PSh(\Atom_n)$ with $(i_{\cO_n,*}K)(Q)\simeq K(Q)$ (\lk{proposition.A.6.1}{Proposition\nobreakspace A.6.1\null }, \lk{lemma.7.4.3}{Lemma\nobreakspace 7.4.3\null }).
Since $\Act_{\cO_n}(P)\simeq\Mol(P)^{\simeq}$ (\lk{theorem.7.1.41}{Theorem\nobreakspace 7.1.41\null }, \lk{lemma.3.2.2}{Lemma\nobreakspace 3.2.2\null }), \lk{proposition.A.6.2}{Proposition\nobreakspace A.6.2\null } and \lk{section*.269}{Proposition\nobreakspace 3.1.19\null \nobreakspace\textup{{\textup  {(i)}}\null }} identify the transpose
\[
  j_{\cO_n,!}(i_{\cO_n,*}K)\longrightarrow\rho_n^*\Map_{\Catn{n}}(-,\Free K)
\]
of $\Free\colon i_{\cO_n,*}K\to j_{\cO_n}^*\rho_n^*\Map_{\Catn{n}}(-,\Free K)$ at each $P\in\Mol_n^+$ with
\[
  \colim_{(P\actto Q)\in\Mol(P)^{\simeq}}K(Q)\xrightarrow{\ \simeq\ }\Map_{\Catn{n}}(P,\Free K).
\]
Because $\rho_n^*\Map_{\Catn{n}}(-,\Free K)\in\Seg(\Mol_n^+)$ (\lk{proposition.5.1.8}{Proposition\nobreakspace 5.1.8\null }, \lk{theorem.7.4.7}{Theorem\nobreakspace 7.4.7\null }), $j_{\cO_n,!}$ restricts to $\Seg_{\cO_n^{\Inert}}(\Spa)\to\Seg_{\cO_n}(\Spa)$ (\lk{corollary.7.4.5}{Corollary\nobreakspace 7.4.5\null }).
Hence $\cO_n$ is extendable by \lk{section*.440}{Definition\nobreakspace 5.1.12\null \nobreakspace\textup{{\textup  {(1)}}\null }} and \lk{proposition.A.6.3}{Proposition\nobreakspace A.6.3\null }, with associated monad $\Tmon{n}$ by \lk{corollary.7.4.8}{Corollary\nobreakspace 7.4.8\null }.
\end{proof}

The pattern $\cO_n$ also satisfies the stronger condition of \cite[{Definition~3.3.16}]{BHS25}, which is not needed below.

\begin{proposition}[Sound extendability of $\cO_n$]
\label{prop:mocc-sound-extendability}
For every $n\geq0$, the algebraic pattern $\cO_n$ (\lk{definition.7.4.4}{Definition\nobreakspace 7.4.4\null }) is soundly extendable in the sense of \cite[{Definition~3.3.16}]{BHS25}.
That is, $\cO_n$ is sound (\cite[{Definition~3.3.4}]{BHS25}), and for every $Z\in\cO_n$ the canonical functor
\[
  (\cO_n^{\Act})_{/Z}\longrightarrow\lim_{E\in(\cO_n^{\mathrm{el}})_{Z/}}(\cO_n^{\Act})_{/E}
\]
is an equivalence of $\infty$-categories.
\end{proposition}
\begin{proof}[prf:mocc-sound-extendability]
For $n=0$, the pattern is a point whose object is elementary (\lk{convention.7.1.47}{Convention\nobreakspace 7.1.47\null }, \lk{lemma.3.1.18}{Lemma\nobreakspace 3.1.18\null }), and both conditions hold.
Assume that $n\geq1$.
For $Z\in\Mol_n^+$ put $J_Z:=(\Atom_n)_{/Z}$, formed in $(\Mol_n^+)^{\Inert}$, so that $(\cO_n^{\mathrm{el}})_{Z/}=J_Z^{\op}$.

\emph{Step~1: the atomic colimit.}
We show that for every $Z\in\Mol_n^+$ the inert maps $\alpha\colon A_\alpha\inertto Z$ in $J_Z$ induce an equivalence in $\Catn{n}$,
\begin{equation}\label{eq:mocc-atomic-colimit}
  \colim_{\alpha\in J_Z}\rho_n(A_\alpha)\xrightarrow{\ \simeq\ }\rho_n(Z).
\end{equation}
By \lk{corollary.7.2.40}{Corollary\nobreakspace 7.2.40\null } and \lk{theorem.3.3.12}{Theorem\nobreakspace 3.3.12\null }, $J_Z$ is the category of elements of the presheaf $\Gen(Z)$ on $\Atom_n$.
It is essentially small, and $\Gen(Z)$ is the colimit over $J_Z$ of the representables $\Gen(A_\alpha)$.
The functor $\Free\colon\Cpd_n\to\Catn{n}$ preserves this colimit (\lk{lemma.2.1.7}{Lemma\nobreakspace 2.1.7\null }).

\emph{Step~2: soundness.}
Let $\omega\colon X\actto Y$ be an active morphism of $\cO_n$, and let $f\colon Y\actto X$ be the corresponding active morphism of $\Mol_n^+$.
For $\alpha\in J_Y$, factor $f\alpha$ in $\Mol_n^+$ as
\[
  A_\alpha\actto S_\alpha\xrightarrow{\ d_\alpha\ }X
  \qquad\text{with }d_\alpha\in\Inert.
\]
This defines a functor $d\colon J_Y\to(\Mol_n^+)^{\Inert}_{/X}$ (\lk{theorem.7.1.41}{Theorem\nobreakspace 7.1.41\null }, \lk{lemma.1.3.3}{Lemma\nobreakspace 1.3.3\null }), and $d_\alpha^{\op}$ is the inert part of $\alpha^{\op}\omega$ in $\cO_n$.
By \cite[{Lemma~3.3.9}]{BHS25}, the pattern $\cO_n$ is sound if for every such $\omega$ and every $\beta\colon B\inertto X$ in $J_X$,
\begin{equation}\label{eq:mocc-soundness-test}
  \colim_{\alpha\in J_Y}\Map_{(\Mol_n^+)^{\Inert}_{/X}}(\beta,d_\alpha)\;\simeq\;\ast.
\end{equation}

By \lk{construction.7.1.44}{Construction\nobreakspace 7.1.44\null }, $\rho_n(d_\alpha)$ is the inert leg of a support of $\rho_n(f\alpha)$ (\lk{definition.1.3.1}{Definition\nobreakspace 1.3.1\null }).
By \lk{equation.7.10}{Equation\nobreakspace 7.10\null } for $Y$, the maps $\rho_n(f\alpha)$ have colimit $\rho_n(f)$ in $(\Catn{n})_{/\rho_n(X)}$.
Since $\rho_n(X)$ is free, \lk{lemma.3.1.12}{Lemma\nobreakspace 3.1.12\null } identifies the colimit of their supports with the support of $\rho_n(f)$, which is $\rho_n(X)$ itself because $\rho_n(f)$ is active.
Under \lk{corollary.2.6.12}{Corollary\nobreakspace 2.6.12\null }, this is an equivalence $\colim_{\alpha\in J_Y}\Gen(S_\alpha)\xrightarrow{\simeq}\Gen(X)$ in $\Cpd_n\simeq\PSh(\Atom_n)$.
Evaluating at $B$ and applying \lk{section*.736}{Proposition\nobreakspace 7.2.38\null \nobreakspace\textup{{\textup  {(i)}}\null }} gives
\[
  \colim_{\alpha\in J_Y}\Map_{(\Mol_n^+)^{\Inert}}(B,S_\alpha)
  \xrightarrow{\ \simeq\ }
  \Map_{(\Mol_n^+)^{\Inert}}(B,X),
\]
induced by composition with the maps $d_\alpha$.
Colimits in $\Spa$ commute with passage to fibres, and the fibres over $\beta$ give \lk{equation.7.11}{Equation\nobreakspace 7.11\null }.

\emph{Step~3: the Segal condition on active slices.}
For every $Z\in\Mol_n^+$, forgetting the mark gives equivalences
\[
  \bigl((\cO_n^{\Act})_{/Z}\bigr)^{\op}
  \;\simeq\;(\Mol_n)_{Z/}
  \;\xrightarrow{\ \simeq\ }\;\Mol\bigl(\rho_n(Z)\bigr)
\]
(\lk{theorem.7.1.41}{Theorem\nobreakspace 7.1.41\null }, \lk{lemma.3.2.1}{Lemma\nobreakspace 3.2.1\null }).
They are natural in $Z$.
Indeed, the functor $Z\mapsto(\cO_n^{\Act})_{/Z}$ of \cite[{Notation~3.3.15}]{BHS25} classifies target evaluation on the active arrows of $\cO_n$, so its opposite classifies source evaluation on the active arrows of $\Mol_n^+$.
The cartesian lift of $a\colon Z\actto W$ along $g\colon Z'\to Z$ is the square
\[
  \dg{97}{65.20804pt}{23.49495pt}{26.57678pt}
\]
given by the factorization of $ag$ (\lk{lemma.1.2.10}{Lemma\nobreakspace 1.2.10\null }).
Realization carries this square to a cartesian lift for restriction of molecules (\lk{construction.7.1.44}{Construction\nobreakspace 7.1.44\null }, \lk{lemma.3.1.3}{Lemma\nobreakspace 3.1.3\null }, \lk{definition.3.1.4}{Definition\nobreakspace 3.1.4\null }).

The opposite of the canonical functor at $Z$ is therefore the restriction functor
\[
  \Mol\bigl(\rho_n(Z)\bigr)\longrightarrow\lim_{\alpha\in J_Z^{\op}}\Mol\bigl(\rho_n(A_\alpha)\bigr),
\]
which is an equivalence by \lk{equation.7.10}{Equation\nobreakspace 7.10\null } and \lk{section*.275}{Theorem\nobreakspace 3.2.3\null \nobreakspace\textup{{\textup  {(i)}}\null }}.
\end{proof}

Every representable presheaf on $\underline{\Mol}_n$ is Segal (\lk{proposition.5.1.8}{Proposition\nobreakspace 5.1.8\null }); by contrast, on $\Mol_n^+$ this fails for every $n\geq2$.

\begin{proposition}[Totality criterion for Segal representables on $\Mol_n^+$]
\label{prop:mocc-segal-representables-total}
Let $n\geq0$ and $P\in\Mol_n^+$.
Then the representable presheaf $\yo(P)\in\PSh(\Mol_n^+)$ belongs to $\Seg(\Mol_n^+)$ (\lk{definition.7.4.2}{Definition\nobreakspace 7.4.2\null }) if and only if $P$ is total (\lk{definition.7.3.1}{Definition\nobreakspace 7.3.1\null }).
In particular, $y(T)\in\Seg(\Mol_n^+)$ for every globular $n$-molecule $T\in\Theta_n$.
\end{proposition}
\begin{proof}[prf:mocc-segal-representables-total]
When $n=0$, $\Mol_0^+=\{c_0\}$ and both conditions hold trivially by \lk{convention.7.1.47}{Convention\nobreakspace 7.1.47\null }; assume now $n\geq1$.
By \lk{corollary.7.4.10}{Corollary\nobreakspace 7.4.10\null }, the Segalification unit $\yo(P)\to\Lseg_{\Mol_n^+}(\yo(P))$ identifies with the map $\rho_n\colon \yo(P)\to\rho_n^*\Map_{\Catn{n}}(-,P)$.
Hence $\yo(P)\in\Seg(\Mol_n^+)$ if and only if $\rho_n\colon\Map_{\Mol_n^+}(Q,P)\to\Map_{\Catn{n}}(Q,P)$ is an equivalence for every $Q\in\Mol_n^+$.
Evaluating at $Q=c_n$ (whose mark is $\id_{c_n}$) identifies this map with $\mu_P\colon\Occ(P)\to\Map(c_n,P)$ by \lk{proposition.7.1.42}{Proposition\nobreakspace 7.1.42\null } and \lk{proposition.7.1.45}{Proposition\nobreakspace 7.1.45\null }; therefore $\yo(P)\in\Seg(\Mol_n^+)$ implies that $\mu_P$ is an equivalence, i.e.\ $P$ is total.
Conversely, if $P$ is total then $\mu_P$ is an equivalence, so for every $Q\in\Mol_n^+$ the cartesian square of \lk{proposition.7.1.45}{Proposition\nobreakspace 7.1.45\null } shows that $\rho_n\colon\Map_{\Mol_n^+}(Q,P)\to\Map_{\Catn{n}}(Q,P)$ is an equivalence, whence $\yo(P)\simeq\rho_n^*\Map_{\Catn{n}}(-,P)\in\Seg(\Mol_n^+)$.
The globular case follows from \lk{section*.774}{Proposition\nobreakspace 7.3.15\null \nobreakspace\textup{{\textup  {(i)}}\null }}.
\end{proof}

\begin{proposition}[The walking scalar's representable is not Segal]
\label{prop:mocc-representable-not-segal}
For every $n\geq2$, $\yo(\mathsf b_n)\notin\Seg(\Mol_n^+)$.
\end{proposition}
\begin{proof}[prf:mocc-representable-not-segal]
By \lk{lemma.7.1.48}{Lemma\nobreakspace 7.1.48\null }, $\mu_{\mathsf b_n}$ is not surjective on components, so $\mathsf b_n$ is not total, and \lk{proposition.7.4.13}{Proposition\nobreakspace 7.4.13\null } applies.
\end{proof}

\begin{proposition}[Saturation of $\cO_n$]
\label{prop:mocc-saturation}
Let $n\geq0$.
The opposite realization functor $\rho_n^{\op}\colon\cO_n\to\underline{\Mol}_n^{\op}$ (\lk{definition.7.4.4}{Definition\nobreakspace 7.4.4\null }) is a Segal morphism of slim extendable algebraic patterns that identifies with the saturation morphism $\sigma_{\cO_n}\colon\cO_n\to\overline{\cO_n}$ (\lk{section*.443}{Definition\nobreakspace 5.1.14\null \nobreakspace\textup{{\textup  {(2)}}\null }}) via an equivalence of algebraic patterns $\overline{\cO_n}\xrightarrow{\simeq}\underline{\Mol}_n^{\op}$.
If $n\leq1$, then $\rho_n^{\op}$ is an equivalence and $\cO_n$ is saturated; if $n\geq2$, then $\cO_n$ is not saturated (\lk{section*.444}{Definition\nobreakspace 5.1.14\null \nobreakspace\textup{{\textup  {(3)}}\null }}).
\end{proposition}
\begin{proof}[prf:mocc-saturation]
The algebraic pattern $\cO_n=(\Mol_n^+)^{\op}$ is slim and extendable (\lk{proposition.7.4.11}{Proposition\nobreakspace 7.4.11\null }).
So is $\underline{\Mol}_n^{\op}$ (\lk{lemma.5.1.16}{Lemma\nobreakspace 5.1.16\null }).
The functor $\rho_n^{\op}$ preserves active morphisms and inert morphisms (\lk{construction.7.1.44}{Construction\nobreakspace 7.1.44\null }, \lk{convention.7.1.47}{Convention\nobreakspace 7.1.47\null }) and restricts to an equivalence on elementary objects (\lk{definition.7.4.4}{Definition\nobreakspace 7.4.4\null }, \lk{definition.7.2.39}{Definition\nobreakspace 7.2.39\null }, \lk{section*.431}{Lemma\nobreakspace 5.1.2\null \nobreakspace\textup{{\textup  {(iv)}}\null }}).
Moreover, $(\rho_n^{\op})^*$ restricts to an equivalence
\[
  \Seg_{\underline{\Mol}_n^{\op}}(\Spa)=\Seg(\underline{\Mol}_n)\xrightarrow{\;\simeq\;}\Seg(\Mol_n^+)=\Seg_{\cO_n}(\Spa)
\]
(\lk{theorem.7.4.7}{Theorem\nobreakspace 7.4.7\null }, \lk{lemma.5.1.16}{Lemma\nobreakspace 5.1.16\null }, \lk{corollary.7.4.5}{Corollary\nobreakspace 7.4.5\null }), so $\rho_n^{\op}$ is a Segal morphism (\lk{section*.786}{Definition\nobreakspace 7.4.6\null \nobreakspace\textup{{\textup  {(1)}}\null }}).
By \lk{proposition.A.6.6}{Proposition\nobreakspace A.6.6\null }, we obtain a commutative square of morphisms of algebraic patterns
\[
  \dg{98}{111.0639pt}{30.33553pt}{27.30551pt}
\]
whose bottom arrow is an equivalence of algebraic patterns.
The right vertical arrow is also an equivalence of algebraic patterns because $\underline{\Mol}_n^{\op}$ is saturated (\lk{lemma.5.1.16}{Lemma\nobreakspace 5.1.16\null }, \lk{proposition.A.6.7}{Proposition\nobreakspace A.6.7\null }).
Hence the composite $\phi:=\sigma_{\underline{\Mol}_n^{\op}}^{-1}\circ\overline{\rho_n^{\op}}\colon\overline{\cO_n}\xrightarrow{\simeq}\underline{\Mol}_n^{\op}$ is an equivalence of algebraic patterns satisfying $\phi\circ\sigma_{\cO_n}\simeq\rho_n^{\op}$.

We distinguish the cases $n\leq1$ and $n\geq2$:
\begin{enumerate}[label=\textup{(\alph*)}]
  \item If $n\leq1$, then $\rho_n$ is an equivalence (\lk{lemma.3.1.18}{Lemma\nobreakspace 3.1.18\null }, \lk{corollary.3.3.21}{Corollary\nobreakspace 3.3.21\null }, \lk{corollary.7.3.17}{Corollary\nobreakspace 7.3.17\null }, \lk{convention.7.1.47}{Convention\nobreakspace 7.1.47\null }).
  Hence for every $P\in\Mol_n^+$, the representable $\yo(P)\simeq\rho_n^*\yo(\rho_n P)$ lies in $\Seg(\Mol_n^+)$ (\lk{lemma.5.1.16}{Lemma\nobreakspace 5.1.16\null }, \lk{corollary.7.4.5}{Corollary\nobreakspace 7.4.5\null }), so $\cO_n$ is saturated (\lk{section*.444}{Definition\nobreakspace 5.1.14\null \nobreakspace\textup{{\textup  {(3)}}\null }}).
  \item If $n\geq2$, then the representable presheaf $\yo(\mathsf b_n)$ is not Segal (\lk{proposition.7.4.14}{Proposition\nobreakspace 7.4.14\null }), so $\cO_n$ is not saturated (\lk{section*.444}{Definition\nobreakspace 5.1.14\null \nobreakspace\textup{{\textup  {(3)}}\null }}, \lk{corollary.7.4.5}{Corollary\nobreakspace 7.4.5\null }).\qedhere
\end{enumerate}
\end{proof}

\endgroup 
\begingroup 
\nn{}

\chapter{Active maps and one-step colimits}\label{chap:actnec-active-necklaces}

Let $F\in\PSh(\Mol_n^+)$.
The comparison map $(\NecOp F)(P)\to(\Lseg F)(P)$ from the one-step necklace functor to Segalification is an equivalence for all $F$ exactly when $P$ is $1$-discrete (\lk{theorem.8.9.8}{Theorem\nobreakspace 8.9.8\null }).
Thus one step suffices for all presheaves if and only if $n\leq2$: for $n\geq3$ the molecule $\Sigma^{n-2}\mathsf b_2$ is not $1$-discrete (\lk{example.8.9.7}{Example\nobreakspace 8.9.7\null }, \lk{proposition.8.9.6}{Proposition\nobreakspace 8.9.6\null }).
The key input is the equivalence $(\NecOp F)|_{\Theta_n}\simeq(\Lseg F)|_{\Theta_n}$ on globular sums (\lk{theorem.8.8.25}{Theorem\nobreakspace 8.8.25\null }), which also computes colimits in $\Seg(\Theta_n)$ by a single application of $\NecOp$ (\lk{corollary.8.9.9}{Corollary\nobreakspace 8.9.9\null }).
In every dimension the sequential colimit of iterates of $\NecOp$ recovers $\Lseg F$ (\lk{theorem.8.3.15}{Theorem\nobreakspace 8.3.15\null }), and every value of $\Lseg F$ is computed by $n$ pullbacks from the computad underlying $(\NecOp F)|_{\Theta_n}$ (\lk{corollary.8.9.10}{Corollary\nobreakspace 8.9.10\null }).

This chapter relies on \lk{section.A.1}{Section\nobreakspace A.1\null }, \lk{section.A.2}{Section\nobreakspace A.2\null }, \lk{section.A.3}{Section\nobreakspace A.3\null }, \lk{section.A.4}{Section\nobreakspace A.4\null }, \lk{section.A.5}{Section\nobreakspace A.5\null }, and \lk{section.A.8}{Section\nobreakspace A.8\null } of the literature appendix.

\section{Arrow classes and mixed pushouts}\label{sec:actnec-mixed-pushouts}

We characterize active arrows of $\Mol_n^+$ in terms of active functors out of realizations (\lk{lemma.8.1.7}{Lemma\nobreakspace 8.1.7\null }).
It follows that objectwise-active natural transformations lift with contractible choice (\lk{corollary.8.1.8}{Corollary\nobreakspace 8.1.8\null }).
Mixed pushouts exist under the hypotheses of \lk{theorem.8.1.15}{Theorem\nobreakspace 8.1.15\null }, and they exist unconditionally for $n\leq2$ (\lk{corollary.8.1.16}{Corollary\nobreakspace 8.1.16\null }).

\begin{notation}[Realization functor and chapter conventions]
\label{not:actnec-realization-functor}
For $n\geq1$, write $\rho_n\colon\Mol_n^+\to\Free_n$ for the underlying-category functor of \lk{construction.7.1.44}{Construction\nobreakspace 7.1.44\null } and \lk{theorem.7.1.41}{Theorem\nobreakspace 7.1.41\null } (composed with the full inclusion $\Free_n\hookrightarrow\Catn{n}$ when realizations are viewed in $\Catn{n}$).
For $n=0$, $\Mol_0^+=\Mol_0\simeq\{\bullet\}$ (\lk{convention.7.1.47}{Convention\nobreakspace 7.1.47\null }) and $\rho_0\colon\Mol_0^+\to\Free_0=\Spa$ picks $c_0=\ast$.
Throughout this chapter, we reserve the symbols $\operatorname{tgt},\operatorname{rep}$ for the necklace-category adjunction, $\operatorname{end}_m^{(r)},\operatorname{mid}_i,\operatorname{half}_1,\operatorname{half}_2,\pi_{\mathrm{cyl}}$ for cylinder structure maps, $\overline{\operatorname{Cancel}}_m^{\Theta}$ for the $\Theta$-cancellation map, and $\operatorname{Bd}_k$, $\operatorname{Res}_F$, $\operatorname{Diag}_k$, $\operatorname{Sk}_k$, and $K_F$ for the boundary, restriction, diagonal, skeletal, and underlying-computad constructions in the cell-limit and necklace sections.
\end{notation}

\begin{lemma}[Inert maps are monic on top two generator spaces]
\label{lem:actnec-inert-top-two-monic}
Let $n\geq1$ and let $j\colon X\inertto Y$ be an inert morphism of $\Mol_n^+$.
Then $\Gen_n(j)\colon\Gen_n(X)\to\Gen_n(Y)$ and $\Gen_{n-1}(j)\colon\Gen_{n-1}(X)\to\Gen_{n-1}(Y)$ are monomorphisms of finite discrete spaces.
\end{lemma}
\begin{proof}[prf:actnec-inert-top-two-monic]
By \lk{theorem.7.1.41}{Theorem\nobreakspace 7.1.41\null } and \lk{definition.7.1.21}{Definition\nobreakspace 7.1.21\null }, $j$ is represented by an occurrence $(\xi,\theta)$ with $\xi=(S\xleftarrow{j_A}A\xactto[\varepsilon_X]X)$, $A=\At(\partial X)$ (\lk{section*.653}{Lemma\nobreakspace 7.1.19\null \nobreakspace\textup{{\textup  {(i)}}\null }}), and $\theta\colon\subst(\xi)\xrightarrow{\simeq}Y$.
Then $\rho_nj\simeq\theta v_\xi$ (\lk{construction.7.1.44}{Construction\nobreakspace 7.1.44\null }).
Let $e\in\Gen_n(S)$ be the hole of $\xi$ (\lk{definition.7.1.3}{Definition\nobreakspace 7.1.3\null }).
By \lk{proposition.7.1.8}{Proposition\nobreakspace 7.1.8\null }, $\Gen(Y)\simeq\Gen(S^-)\amalg_{\Gen(A_{<n})}\Gen(X)$, with $\Gen(j)$ the inclusion of $\Gen(X)$.
By \lk{section*.321}{Theorem\nobreakspace 3.4.7\null \nobreakspace\textup{{\textup  {(i)}}\null }} and \lk{lemma.2.1.7}{Lemma\nobreakspace 2.1.7\null }, the top two generator spaces are finite discrete and satisfy
\[
  \Gen_n(Y)\simeq\bigl(\Gen_n(S)\setminus\{e\}\bigr)\amalg\Gen_n(X),
  \qquad
  \Gen_{n-1}(Y)\simeq\Gen_{n-1}(S)\mathop{\amalg}_{\Gen_{n-1}(A)}\Gen_{n-1}(X),
\]
with $\Gen_n(j)$ a summand inclusion, hence monic.
By \lk{section*.322}{Theorem\nobreakspace 3.4.7\null \nobreakspace\textup{{\textup  {(ii)}}\null }}, $\Gen_{n-1}(j_A)\colon\Gen_{n-1}(A)\to\Gen_{n-1}(S)$ is a monomorphism.
Hence $\Gen_{n-1}(S)\simeq\Gen_{n-1}(A)\amalg C$ (\lk{lemma.1.1.5}{Lemma\nobreakspace 1.1.5\null }).
Pushing out along $\Gen_{n-1}(A)\to\Gen_{n-1}(X)$ gives $\Gen_{n-1}(Y)\simeq\Gen_{n-1}(X)\amalg C$ under $\Gen_{n-1}(X)$.
Hence $\Gen_{n-1}(j)$ is a monomorphism.
\end{proof}

\begin{definition}[Active maps computadic through a skeleton]
\label{def:actnec-computadic-through}
Let $0\leq r\leq n$ and let $f\colon X\actto Q$ be an active morphism of $\Mol_n^+$.
We say that $f$ is \emph{computadic through dimension~$r$} if the truncated functor $(\rho_n f)_{\leq r}\colon(\rho_n X)_{\leq r}\to(\rho_n Q)_{\leq r}$ is inert in $\Catn{r}$.
\end{definition}

\begin{lemma}[Computadic maps realize computad maps]
\label{lem:actnec-computadic-through}
Let $0\leq r\leq n$ and let $f\colon X\actto Q$ be an active morphism of $\Mol_n^+$.
\begin{enumerate}[label=\textup{(\roman*)}]
  \item\ilb{item:actnec-computadic-through-map}
  The morphism $f$ is computadic through dimension~$r$ (\lk{definition.8.1.3}{Definition\nobreakspace 8.1.3\null }) if and only if $(\rho_n f)_{\leq r}\simeq\Free(f_{\leq r})$ for a computad map $f_{\leq r}\colon\Gen(X)_{\leq r}\to\Gen(Q)_{\leq r}$ in $\Cpd_r$, unique up to contractible choice; we write $f_{\leq r}$ for this map.
  \item\ilb{item:actnec-computadic-through-zero}
  Every active morphism $f$ of $\Mol_n^+$ is computadic through dimension~$0$.
\end{enumerate}
\end{lemma}
\begin{proof}[prf:actnec-computadic-through]
Assertion~\lk{section*.799}{\textup{{\textup  {(i)}}\null }} follows from \lk{corollary.2.4.1}{Corollary\nobreakspace 2.4.1\null } and \lk{theorem.2.6.2}{Theorem\nobreakspace 2.6.2\null }.
Assertion~\lk{section*.800}{\textup{{\textup  {(ii)}}\null }} holds because every map of spaces is inert (\lk{section*.95}{Lemma\nobreakspace 1.2.17\null \nobreakspace\textup{{\textup  {(iii)}}\null }}).
\end{proof}

\begin{notation}[Active arrow categories and active lifts]
\label{not:actnec-active-arrow-categories}
For $n\geq0$, write $\operatorname{Ar}_{\Act}(\Mol_n^+)\subseteq\Fun([1],\Mol_n^+)$ and $\operatorname{Ar}_{\Act}(\Free_n)\subseteq\Fun([1],\Free_n)$ for the full subcategories spanned by the active arrows.
For an $\infty$-category $\cC$ and a functor $H\colon\cC\to\Mol_n^+$, write $\Lift_{\Act}(H)$ for the fibre over $H$ of $\ev_0\colon\Fun(\cC,\operatorname{Ar}_{\Act}(\Mol_n^+))\to\Fun(\cC,\Mol_n^+)$, and write $\Lift_{\Act}(\rho_n H)$ for the fibre over $\rho_n H$ of $\ev_0\colon\Fun(\cC,\operatorname{Ar}_{\Act}(\Free_n))\to\Fun(\cC,\Free_n)$.
\end{notation}

\begin{lemma}[Active precomposition is cartesian over underlying categories]
\label{lem:actnec-active-cartesian}
Let $n\geq0$, let $a\colon U\actto V$ be an active morphism of $\Mol_n^+$, and let $W\in\Mol_n^+$.
Then the naturality square
\[
  \dg{99}{199.1305pt}{31.3061pt}{33.69115pt}
\]
is cartesian, naturally in $a\in\operatorname{Ar}_{\Act}(\Mol_n^+)$ (\lk{notation.8.1.5}{Notation\nobreakspace 8.1.5\null }) and $W\in\Mol_n^+$.
\end{lemma}
\begin{proof}[prf:actnec-active-cartesian]
By \lk{proposition.7.1.45}{Proposition\nobreakspace 7.1.45\null } (tautological for $n=0$ by \lk{convention.7.1.47}{Convention\nobreakspace 7.1.47\null }), for all $P,W\in\Mol_n^+$ with active mark $p_P\colon c_n\actto P$, the map $\rho_n\colon\Map_{\Mol_n^+}(P,W)\to\Map(\rho_n P,\rho_n W)$ is the base change of $\mu_W\colon\Occ(W)\to\Map(c_n,\rho_n W)$ along $\ev_{p_P}$.
This cartesian square is natural in $W\in\Mol_n^+$ and in $P\in(\Mol_n^+)^{\Act}$.
Consider the commutative diagram
\[
  \dg{100}{304.9797pt}{30.40524pt}{30.15524pt}
\]
Since $p_V\simeq a\circ p_U$ in $\Mol_n\simeq(\Mol_n^+)^{\Act}$, the right square and the outer rectangle are the cartesian squares above for $U$ and $V$.
Hence the left square is cartesian by pullback cancellation \cite[{Proposition~7.6.2.40, \href{https://kerodon.net/tag/03FZ}{Tag\nobreakspace 03FZ}}]{Lur18}, naturally in $a$ and $W$.
\end{proof}

The pullback in \lk{lemma.8.1.6}{Lemma\nobreakspace 8.1.6\null } is the mapping-space criterion for an active arrow to be $\rho_n$-cocartesian.
The next lemma upgrades it to arrow categories: active arrows lift uniquely with prescribed source, functorially.

\begin{lemma}[Active arrows of $\Mol_n^+$ are active functors out of realizations]
\label{lem:actnec-active-quotient-descent}
Let $n\geq1$, with \lk{notation.8.1.5}{Notation\nobreakspace 8.1.5\null }.
The functor
\[
  R\colon\operatorname{Ar}_{\Act}(\Mol_n^+)\longrightarrow\Mol_n^+\mathop{\times}_{\Free_n}\operatorname{Ar}_{\Act}(\Free_n),
  \qquad
  a\longmapsto\bigl(\ev_0(a),\rho_n(a)\bigr),
\]
where the fibre product is formed along $\rho_n\colon\Mol_n^+\to\Free_n$ and $\ev_0$, is an equivalence of $\infty$-categories.
\end{lemma}
\begin{proof}[prf:actnec-active-quotient-descent]
Every object of $\Mol_n^+$ has a free underlying category (\lk{theorem.7.1.41}{Theorem\nobreakspace 7.1.41\null }, \lk{definition.3.1.1}{Definition\nobreakspace 3.1.1\null }), and $\rho_n$ preserves active arrows (\lk{construction.7.1.44}{Construction\nobreakspace 7.1.44\null }), so $R$ is well defined.

\emph{Step~1: $R$ is essentially surjective.}
Let $X\in\Mol_n^+$ have underlying marked molecule $(\rho_nX,p_X)\in\Mol_n$, and let $q\colon\rho_nX\actto Y$ be an active functor with $Y\in\Free_n$.
The composite $q\circ p_X\colon c_n\to Y$ is active (\lk{section*.84}{Proposition\nobreakspace 1.2.15\null \nobreakspace\textup{{\textup  {(ii)}}\null }}), so $(Y,q\circ p_X)\in\Mol_n$ (\lk{definition.3.1.1}{Definition\nobreakspace 3.1.1\null }) and $q$ defines a morphism $(\rho_nX,p_X)\to(Y,q\circ p_X)$ in $\Mol_n\simeq(\Mol_n^+)^{\Act}$ (\lk{theorem.7.1.41}{Theorem\nobreakspace 7.1.41\null }).
This yields an active arrow $a$ of $\Mol_n^+$ with source $X$ and $\rho_n(a)\simeq q$, so $R(a)\simeq(X,q)$.

\emph{Step~2: $R$ is fully faithful.}
Let $a\colon U\actto V$ and $a'\colon U'\actto V'$ be objects of $\operatorname{Ar}_{\Act}(\Mol_n^+)$.
By \cite[{Proposition~5.1}]{HGN17} applied to $[1]$,
\[
  \Map_{\operatorname{Ar}_{\Act}(\Mol_n^+)}(a,a')
  \;\simeq\;
  \Map_{\Mol_n^+}(U,U')\mathop{\times}_{\Map_{\Mol_n^+}(U,V')}\Map_{\Mol_n^+}(V,V'),
\]
formed along $a'_*$ and $a^*$, and the same formula holds in $\operatorname{Ar}_{\Act}(\Free_n)$.
Working in the shifted universe pair $(\mathcal U_1,\mathcal U_2)$ of \lk{convention.1.1.1}{Convention\nobreakspace 1.1.1\null }, mapping spaces in a fibre product of $\infty$-categories are the fibre products of mapping spaces, giving
\begin{equations*}[rL]
  \Map\bigl(R(a),R(a')\bigr)
  &\simeq\Map_{\Mol_n^+}(U,U')\mathop{\times}_{\Map(\rho_nU,\rho_nU')}\\
  &\qquad\Bigl(\Map(\rho_nU,\rho_nU')\mathop{\times}_{\Map(\rho_nU,\rho_nV')}\Map(\rho_nV,\rho_nV')\Bigr)\\
  &\simeq\Map_{\Mol_n^+}(U,U')\mathop{\times}_{\Map(\rho_nU,\rho_nV')}\Map(\rho_nV,\rho_nV'),
\end{equations*}
formed along $f\mapsto\rho_n(a'\circ f)$ and $(\rho_na)^*$.
The map induced by $R$ is $\id_{\Map_{\Mol_n^+}(U,U')}$ on the left factor and $\rho_n$ on the base and right factor; its right-hand square is cartesian by \lk{lemma.8.1.6}{Lemma\nobreakspace 8.1.6\null } at $W=V'$.
Substituting this pullback into the first fibre product and cancelling \cite[{Proposition~7.6.2.40, \href{https://kerodon.net/tag/03FZ}{Tag\nobreakspace 03FZ}}]{Lur18} shows that $R$ induces an equivalence on mapping spaces.
Hence $R$ is an equivalence of $\infty$-categories.
\end{proof}

\begin{corollary}[Objectwise-active transformations lift along $\rho_n$]
\label{cor:actnec-active-transformations-lift}
Let $n\geq1$, let $\cC$ be an $\infty$-category, and let $H\colon\cC\to\Mol_n^+$ be a functor.
With \lk{notation.8.1.5}{Notation\nobreakspace 8.1.5\null }, $\rho_n$ induces an equivalence of $\infty$-categories
\[
  \Lift_{\Act}(H)\xrightarrow{\ \simeq\ }\Lift_{\Act}(\rho_n H).
\]
In particular, for every functor $K\colon\cC\to\Free_n$ and every objectwise-active natural transformation $q\colon\rho_n H\Rightarrow K$, the space of quadruples $(K^+,q^+,\theta,h)$ consisting of
\begin{enumerate}[label=\textup{(\arabic*)}]
  \item a functor $K^+\colon\cC\to\Mol_n^+$,
  \item an objectwise-active natural transformation $q^+\colon H\Rightarrow K^+$,
  \item a natural equivalence $\theta\colon\rho_n K^+\xrightarrow{\simeq}K$, and
  \item a homotopy $h\colon\theta\circ\rho_n(q^+)\simeq q$
\end{enumerate}
is contractible.
\end{corollary}
\begin{proof}[prf:actnec-active-transformations-lift]
Because $\Fun(\cC,-)$ preserves pullbacks and equivalences, applying $\Fun(\cC,-)$ to \lk{lemma.8.1.7}{Lemma\nobreakspace 8.1.7\null } gives an equivalence over $\Fun(\cC,\Mol_n^+)$,
\[
  \Fun\bigl(\cC,\operatorname{Ar}_{\Act}(\Mol_n^+)\bigr)
  \xrightarrow{\ \simeq\ }
  \Fun(\cC,\Mol_n^+)\mathop{\times}_{\Fun(\cC,\Free_n)}\Fun\bigl(\cC,\operatorname{Ar}_{\Act}(\Free_n)\bigr).
\]
Passing to fibres over $H\in\Fun(\cC,\Mol_n^+)$ yields $\Lift_{\Act}(H)\xrightarrow{\simeq}\Lift_{\Act}(\rho_n H)$.
The space of quadruples $(K^+,q^+,\theta,h)$ is the fibre over $(K,q)$ of the induced equivalence of cores $\Lift_{\Act}(H)^{\simeq}\xrightarrow{\simeq}\Lift_{\Act}(\rho_n H)^{\simeq}$, hence is contractible; likewise, equivalences between objects of $\Lift_{\Act}(\rho_n H)$ lift uniquely up to contractible choice to equivalences in $\Lift_{\Act}(H)$.
\end{proof}

\begin{lemma}[Realization reflects active and inert arrows]
\label{lem:actnec-realization-classes}
Let $n\geq0$ and let $u\colon P\to Q$ be a morphism of $\Mol_n^+$.
Then $u$ is active in $\Mol_n^+$ if and only if $\rho_n u$ is active in $\Catn{n}$, and $u$ is inert in $\Mol_n^+$ if and only if $\rho_n u$ is inert in $\Catn{n}$.
\end{lemma}
\begin{proof}[prf:actnec-realization-classes]
For $n=0$, $\Mol_0^+\simeq\ast$ (\lk{convention.7.1.47}{Convention\nobreakspace 7.1.47\null }) and the claim is trivial; assume $n\geq1$.
By \lk{construction.7.1.44}{Construction\nobreakspace 7.1.44\null }, $\rho_n$ preserves active and inert arrows; we check that it reflects equivalences on both classes.
On active arrows, $\Mol_n\hookrightarrow(\Catn{n})_{c_n/}\to\Catn{n}$ is conservative (\lk{definition.3.1.1}{Definition\nobreakspace 3.1.1\null }).
On inert arrows, let $j\colon M\inertto Q$ be represented by an occurrence $(\xi,\theta)$ with $\theta\colon\subst(\xi)\xrightarrow{\simeq}Q$, so that $\rho_n j\simeq\theta v_\xi$ (\lk{definition.7.1.21}{Definition\nobreakspace 7.1.21\null }, \lk{construction.7.1.44}{Construction\nobreakspace 7.1.44\null }).
If $\rho_n j$ is an equivalence, then so is $v_\xi$.
By \lk{section*.660}{Proposition\nobreakspace 7.1.23\null \nobreakspace\textup{{\textup  {(i)}}\null }}, $\xi$ is trivial, so $j$ is an equivalence.
Factoring $u$ in $\Mol_n^+$ as $P\xactto[a]M\xinertto[j]Q$ yields an active--inert factorization $\rho_n(j)\circ\rho_n(a)$ of $\rho_n u$ in $\Catn{n}$; if $\rho_n u$ is active (respectively inert), uniqueness of factorizations (\lk{section*.88}{Proposition\nobreakspace 1.2.15\null \nobreakspace\textup{{\textup  {(vi)}}\null }}) makes $\rho_n j$ (respectively $\rho_n a$) and hence $j$ (respectively $a$) an equivalence.
\end{proof}

\begin{lemma}[Pushout detection and lifting in $\Mol_n^+$]
\label{lem:actnec-pushout-criterion}
Let $n\geq0$.
\begin{enumerate}[label=\textup{(\roman*)}]
  \item\ilb{item:actnec-pushout-criterion-detection}
  A commutative square in $\Mol_n^+$ with parallel active legs $f\colon X\actto Q$ and $g\colon Y\actto Y'$,
  \[
    \dg{101}{72.37585pt}{30.10986pt}{30.8562pt}
  \]
  is a pushout in $\Mol_n^+$ whenever its image under $\rho_n$ is a pushout in $\Catn{n}$.
  \item\ilb{item:actnec-pushout-criterion-lifting}
  Given a span $Y\xleftarrow{j}X\xactto[f]Q$ in $\Mol_n^+$ with $j$ inert and $f$ active, suppose there exist $\bar Y'\in\Free_n$, an active functor $\bar g\colon\rho_n Y\actto\bar Y'$, and an inert functor $\bar j'\colon\rho_n Q\inertto\bar Y'$ forming a pushout square in $\Catn{n}$:
  \[
    \dg{102}{92.97766pt}{31.7971pt}{33.13496pt}
  \]
  Equip $\bar Y'$ with the mark $\bar g\circ p_Y$ to form $Y'\in\Mol_n^+$.
  Then the span admits a pushout square in $\Mol_n^+$ with active right leg $g\colon Y\actto Y'$ and inert bottom leg $j'\colon Q\inertto Y'$ lifting $\bar g$ and $\bar j'$ along $\rho_n$.
\end{enumerate}
\end{lemma}
\begin{proof}[prf:actnec-pushout-criterion]
\emph{Assertion~\lk{section*.806}{\textup{{\textup  {(i)}}\null }}.}
For every $W\in\Mol_n^+$, mapping the square into $W$ and applying $\rho_n$ yields a cube whose bottom face is cartesian (as the realized square is a pushout in $\Catn{n}$) and whose vertical faces along $f$ and $g$ are cartesian by \lk{lemma.8.1.6}{Lemma\nobreakspace 8.1.6\null }.
Pullback pasting and cancellation \cite[{Proposition~7.6.2.40, \href{https://kerodon.net/tag/03FZ}{Tag\nobreakspace 03FZ}}]{Lur18} make the top face cartesian for all $W$, so the square is a pushout in $\Mol_n^+$.

\emph{Assertion~\lk{section*.807}{\textup{{\textup  {(ii)}}\null }}.}
For $n=0$, every active map is an equivalence of contractible spaces (\lk{convention.7.1.47}{Convention\nobreakspace 7.1.47\null }, \lk{lemma.3.1.18}{Lemma\nobreakspace 3.1.18\null }), and the claim is tautological; assume $n\geq1$.
Under $\Mol_n\simeq(\Mol_n^+)^{\Act}$ (\lk{theorem.7.1.41}{Theorem\nobreakspace 7.1.41\null }), $\bar g$ defines an active morphism $g\colon Y\actto Y'$ in $\Mol_n^+$.
Let $\chi\colon\rho_n(g\circ j)\simeq\bar j'\circ\rho_n f$ be the commutativity homotopy of the given pushout square.
Then $(g\circ j,\bar j',\chi)$ is a point of the pullback of the other three corners of the cartesian square of \lk{lemma.8.1.6}{Lemma\nobreakspace 8.1.6\null } for $f$ and $W=Y'$, so the fibre of $\Map_{\Mol_n^+}(Q,Y')$ over it is contractible.
A point of this fibre consists of a morphism $j'\colon Q\to Y'$, homotopies $h\colon j'\circ f\simeq g\circ j$ and $\bar h\colon\rho_n j'\simeq\bar j'$, and a homotopy
\[
  \chi\circ\rho_n(h)\;\simeq\;\bar h\circ\rho_n f.
\]
Hence $\bar h$ identifies the image under $\rho_n$ of the square defined by $h$ with the given pushout square.
Since $\rho_n j'\simeq\bar j'$ is inert, $j'$ is inert by \lk{lemma.8.1.9}{Lemma\nobreakspace 8.1.9\null }, and the square defined by $h$ is a pushout in $\Mol_n^+$ by~\lk{section*.806}{\textup{{\textup  {(i)}}\null }}.
\end{proof}

\begin{definition}[Mixed spans and mixed pushouts]
\label{def:actnec-mixed-spans}
For $n\geq0$, a \emph{mixed span} in $\Mol_n^+$ is a span $Y\xleftarrow{j}X\xactto[f]Q$ with $j$ inert and $f$ active.
A \emph{mixed pushout} is a pushout square of a mixed span.
\end{definition}

\begin{hypothesis}[Cutoff condition on a mixed span]
\label{hyp:actnec-mixed-span-cutoff}
Fix $n\geq1$, $0\leq r\leq n$, and a mixed span $Y\xleftarrow{j}X\xactto[f]Q$ in $\Mol_n^+$ (\lk{definition.8.1.11}{Definition\nobreakspace 8.1.11\null }) such that $f$ is computadic through dimension~$r$ (\lk{definition.8.1.3}{Definition\nobreakspace 8.1.3\null }) and $\Gen_d(j)\colon\Gen_d(X)\to\Gen_d(Y)$ is a monomorphism for every $r<d\leq n-2$.
\end{hypothesis}

\begin{proposition}[Underlying mixed pushouts in $\Catn{n}$]
\label{prop:actnec-underlying-mixed-pushout}
Assume \lk{hypothesis.8.1.12}{Hypothesis\nobreakspace 8.1.12\null }.
By \lk{lemma.8.1.2}{Lemma\nobreakspace 8.1.2\null }, $\Gen_d(j)$ is also a monomorphism for $d\in\{n-1,n\}$; write $\Gen_d(Y)\simeq\Gen_d(X)\amalg C_d$ for the complementary unions of components ($r<d\leq n$, \lk{lemma.1.1.5}{Lemma\nobreakspace 1.1.5\null }).
Then the pushout $Y'=(\rho_n Y)\amalg_{\rho_n X}(\rho_n Q)$ in $\Catn{n}$, with mark induced from $Y$, is an $n$-molecule with active leg $\bar g\colon\rho_n Y\actto Y'$ and inert leg $\bar j'\colon\rho_n Q\inertto Y'$ satisfying:
\begin{enumerate}[label=\textup{(\roman*)}]
  \item\ilb{item:actnec-underlying-mixed-pushout-computadic-pushouts-cutoff-dimension}
  $\bar g$ is computadic through dimension~$r$, with $\Gen(Y')_{\leq r}\simeq\Gen(Y)_{\leq r}\amalg_{\Gen(X)_{\leq r}}\Gen(Q)_{\leq r}$;
  \item\ilb{item:actnec-underlying-mixed-pushout-complementary-generators-above-cutoff}
  for every $r<d\leq n$, $\Gen_d(Y')\simeq\Gen_d(Q)\amalg C_d$, where $\Gen_d(\bar j')$ is the summand inclusion of $\Gen_d(Q)$, and on the complementary summand $C_d$ we have $\bar g_*\circ\gamma_Y|_{C_d}\simeq\gamma_{Y'}|_{C_d}\colon C_d\to\Map(c_d,Y')$ with attaching map $\partial_{Y'}|_{C_d}\simeq(\bar g_{\leq d-1})_*\circ\partial_Y|_{C_d}\colon C_d\to\Map(\partial c_d,Y'_{\leq d-1})$;
  \item\ilb{item:actnec-underlying-mixed-pushout-preservation-generator-monomorphisms}
  $\Gen_d(\bar j')$ is a monomorphism in every dimension $0\leq d\leq n$ in which $\Gen_d(j)$ is a monomorphism.
\end{enumerate}
\end{proposition}
\begin{proof}[prf:actnec-underlying-mixed-pushout]
Write $K=\Gen(X)$, $L=\Gen(Y)$, $M=\Gen(Q)$, let $h\colon K\to L$ be the computad map with $\Free h=\rho_n j$ (\lk{theorem.2.6.2}{Theorem\nobreakspace 2.6.2\null }), and let $f_{\leq r}\colon K_{\leq r}\to M_{\leq r}$ realize $(\rho_n f)_{\leq r}$ (\lk{section*.799}{Lemma\nobreakspace 8.1.4\null \nobreakspace\textup{{\textup  {(i)}}\null }}).
Form $N_r=L_{\leq r}\amalg_{K_{\leq r}}M_{\leq r}$ in $\Cpd_r$ and $N^{(0)}=N_r\amalg_{M_{\leq r}}M$ in $\Cpd_n$ (\lk{lemma.2.1.7}{Lemma\nobreakspace 2.1.7\null }).
Because $\Free$ and $\Gen_d$ preserve small colimits (\lk{lemma.2.1.7}{Lemma\nobreakspace 2.1.7\null }),
\[
  Y_r=(\Free L_{\leq r})\mathop{\amalg}_{\Free K_{\leq r}}(\Free M)
  \;\simeq\;\Free(N_r)\mathop{\amalg}_{\Free M_{\leq r}}(\Free M)
  \;\simeq\;\Free(N^{(0)})
\]
satisfies $(N^{(0)})_{\leq r}\simeq N_r$ and $\Gen_d(M)\xrightarrow{\simeq}\Gen_d(N^{(0)})$ for $r<d\leq n$.
Both legs $\Free(N_r),\Free M\inertto Y_r$ are inert (\lk{theorem.2.6.2}{Theorem\nobreakspace 2.6.2\null }).
For $0\leq d\leq r$, if $\Gen_d(h)$ is a monomorphism then $\Gen_d(L)\simeq\Gen_d(K)\amalg C'_d$ (\lk{lemma.1.1.5}{Lemma\nobreakspace 1.1.5\null }), so $\Gen_d(N_r)\simeq\Gen_d(M)\amalg C'_d$ under $\Gen_d(M)$.
Hence $\Gen_d(M)\to\Gen_d(N_r)$ is a monomorphism.

Put $L'=L_{\leq r}\amalg_{K_{\leq r}}K$ in $\Cpd_n$.
By \lk{lemma.2.1.7}{Lemma\nobreakspace 2.1.7\null }, $L'\to L$ is an equivalence on generators through dimension~$r$ and is $\Gen_d(h)$ in every degree $d>r$, hence is monic on generators in all degrees with complements $C_d$ for $d>r$ and empty complements otherwise.
The maps $\Free L_{\leq r}\to Y_r$ and $\Free K\xrightarrow{\rho_n f}\Free M\to Y_r$ agree over $\Free K_{\leq r}$, inducing $\Free L'\to Y_r$, and pushout pasting in the diagram
\[
  \dg{103}{175.46063pt}{42.11827pt}{42.11827pt}
\]
identifies $Y_r\amalg_{\Free L'}\Free L\simeq\Free M\amalg_{\Free K}\Free L=Y'$.
By \lk{proposition.2.8.4}{Proposition\nobreakspace 2.8.4\null }, $Y'\in\Free_n$ and $Y_r\inertto Y'$ is inert, adjoining exactly the complements $C_d$ ($r<d\leq n$), with $\bar g_*\circ\gamma_Y|_{C_d}\simeq\gamma_{Y'}|_{C_d}$ and attaching map $\partial_{Y'}|_{C_d}\simeq(\bar g_{\leq d-1})_*\circ\partial_Y|_{C_d}$.
Together with the computation of $Y_r$ this proves~\lk{section*.809}{\textup{{\textup  {(i)}}\null }}--\lk{section*.811}{\textup{{\textup  {(iii)}}\null }}, with $\bar j'$ the composite $\Free M\inertto Y_r\inertto Y'$.
Finally, $\bar g$ is active as the cobase change of $\rho_n f$ (\lk{section*.83}{Proposition\nobreakspace 1.2.15\null \nobreakspace\textup{{\textup  {(i)}}\null }}), so the induced mark makes $Y'$ an $n$-molecule (\lk{definition.3.1.1}{Definition\nobreakspace 3.1.1\null }).
\end{proof}

\begin{lemma}[Inert legs disjoint from $j$ stay inert in the underlying mixed pushout]
\label{lem:actnec-disjoint-inert-legs}
Assume \lk{hypothesis.8.1.12}{Hypothesis\nobreakspace 8.1.12\null } with $r=0$, and let $Y'$ and $\bar g\colon\rho_n Y\actto Y'$ be the underlying pushout of \lk{proposition.8.1.13}{Proposition\nobreakspace 8.1.13\null } with complementary summands $C_d\subseteq\Gen_d(Y')$ ($1\leq d\leq n$).
If $j_1\colon X_1\inertto Y$ is an inert morphism of $\Mol_n^+$ whose maps $\Gen_d(j_1)\colon\Gen_d(X_1)\to\Gen_d(Y)$ ($1\leq d\leq n$) are monomorphisms with images disjoint from $\Gen_d(j)$, then $\bar g\circ\rho_n j_1\colon\rho_n X_1\to Y'$ is inert in $\Catn{n}$ and induces monomorphisms $\Gen_d(\bar g\circ\rho_n j_1)$ factoring through $C_d\subseteq\Gen_d(Y')$ for every $1\leq d\leq n$.
\end{lemma}
\begin{proof}[prf:actnec-disjoint-inert-legs]
Since $\Gen_d(j_1)$ is a monomorphism disjoint from $\Gen_d(j)$ for $1\leq d\leq n$, it factors as a monomorphism $u_d\colon\Gen_d(X_1)\to C_d\hookrightarrow\Gen_d(Y)$.
We show by induction on $0\leq d\leq n$ that $(\bar g\circ\rho_n j_1)_{\leq d}$ realizes a computad map $\psi_d\colon\Gen(X_1)_{\leq d}\to\Gen(Y')_{\leq d}$ whose $k$-component is $u_k\colon\Gen_k(X_1)\to C_k\hookrightarrow\Gen_k(Q)\amalg C_k=\Gen_k(Y')$ for every $1\leq k\leq d$.

\emph{Base case $d=0$.}
$(\bar g\circ\rho_n j_1)_{\leq0}$ is a map of spaces $\Gen_0(X_1)\to\Gen_0(Y')$, hence lies in $\Cpd_0$.

\emph{Inductive step $d-1\to d$ ($1\leq d\leq n$).}
By \lk{section*.810}{Proposition\nobreakspace 8.1.13\null \nobreakspace\textup{{\textup  {(ii)}}\null }} and the induction hypothesis $\Free(\psi_{d-1})\simeq(\bar g\circ\rho_n j_1)_{\leq d-1}$, the attaching maps and $d$-cell generator maps on $\Gen_d(X_1)$ satisfy the space-level homotopies
\begin{equations*}[rL]
  \partial_{Y'}\circ u_d
  &\simeq(\bar g_{\leq d-1})_*\circ\partial_Y\circ\Gen_d(j_1)
   \simeq(\bar g\circ\rho_n j_1)_{\leq d-1,*}\circ\partial_{X_1}
   \simeq\Free(\psi_{d-1})_*\circ\partial_{X_1},\\
  \gamma_{Y'}\circ u_d
  &\simeq\bar g_*\circ\gamma_Y\circ\Gen_d(j_1)
   \simeq(\bar g\circ\rho_n j_1)_*\circ\gamma_{X_1}.
\end{equations*}
By the recursive definition and universal property of cell attachments (\lk{definition.2.1.2}{Definition\nobreakspace 2.1.2\null }), $\psi_{d-1}$ extends along $u_d\colon\Gen_d(X_1)\to C_d\hookrightarrow\Gen_d(Y')$ to a computad map $\psi_d\colon\Gen(X_1)_{\leq d}\to\Gen(Y')_{\leq d}$ with $\Free(\psi_d)\simeq(\bar g\circ\rho_n j_1)_{\leq d}$.

Taking $d=n$ shows that $\bar g\circ\rho_n j_1\simeq\Free(\psi_n)$ is inert in $\Catn{n}$ (\lk{theorem.2.6.2}{Theorem\nobreakspace 2.6.2\null }) with monic $d$-generator components factoring through $C_d$ for $1\leq d\leq n$.
\end{proof}

\begin{theorem}[Mixed pushouts]
\label{thm:actnec-mixed-pushouts}
Let $n\geq1$, and let $Y\xleftarrow{j}X\xactto[f]Q$ be a mixed span in $\Mol_n^+$ (\lk{definition.8.1.11}{Definition\nobreakspace 8.1.11\null }).
\begin{enumerate}[label=\textup{(\roman*)}]
  \item\ilb{item:actnec-mixed-pushouts-generator-embeddings}
  Under \lk{hypothesis.8.1.12}{Hypothesis\nobreakspace 8.1.12\null }, the span has a pushout square in $\Mol_n^+$,
  \[
    \dg{104}{72.37585pt}{30.10986pt}{30.8562pt}
  \]
  with $g$ active and $j'$ inert, whose image under $\rho_n$ is a pushout in $\Catn{n}$.
  \item\ilb{item:actnec-mixed-pushouts-profile-preserving-maps}
  If $\partial f\colon\partial X\to\partial Q$ is an equivalence in $\partial\Mol_n$, the span has a pushout square in $\Mol_n^+$, with $g$ active and $j'$ inert, whose image under $\rho_n$ is a pushout in $\Catn{n}$.
\end{enumerate}
\end{theorem}
\begin{proof}[prf:actnec-mixed-pushouts]
\emph{Assertion~\lk{section*.814}{\textup{{\textup  {(i)}}\null }}.}
\lk{proposition.8.1.13}{Proposition\nobreakspace 8.1.13\null } constructs the realized pushout $Y'=(\rho_n Y)\amalg_{\rho_n X}(\rho_n Q)$ as an $n$-molecule with active leg $\bar g$ and inert leg $\bar j'$, and \lk{section*.807}{Lemma\nobreakspace 8.1.10\null \nobreakspace\textup{{\textup  {(ii)}}\null }} lifts this square to a pushout in $\Mol_n^+$ with $g$ active and $j'$ inert.

\emph{Assertion~\lk{section*.815}{\textup{{\textup  {(ii)}}\null }}.}
Represent $j$ by an occurrence $(\xi,\theta)$ with $\xi=(S\xleftarrow{j_A}A\xactto[\varepsilon_X]X)$ and $A=\At(\partial X)$ (\lk{theorem.7.1.41}{Theorem\nobreakspace 7.1.41\null }, \lk{definition.7.1.21}{Definition\nobreakspace 7.1.21\null }, \lk{section*.653}{Lemma\nobreakspace 7.1.19\null \nobreakspace\textup{{\textup  {(i)}}\null }}).
Identify $Y$ with $\subst(\xi)$ along $\theta$, so that $\rho_n Y\simeq S\amalg_A\rho_n X$ and $\rho_n j\simeq v_\xi$ (\lk{construction.7.1.44}{Construction\nobreakspace 7.1.44\null }).
Since $\partial f$ is an equivalence, $t_Q=f\circ\varepsilon_X\colon A\actto Q$ is a frame.
This gives a substitution span $\xi'=(S\xleftarrow{j_A}A\xactto[t_Q]Q)$ and a morphism $\phi=(\id_S,\id_A,f)\colon\xi\to\xi'$ of $\SubSpan_n$ (\lk{definition.7.1.3}{Definition\nobreakspace 7.1.3\null }).
By \lk{corollary.7.1.46}{Corollary\nobreakspace 7.1.46\null }, $\phi$ corresponds to a commutative square $g\circ j\simeq j'\circ f$ in $\Mol_n^+$ with $Y'=\subst(\xi')$, $j'$ inert, and $g=\subst(\phi)$ active.
Its image under $\rho_n$ is the square from $\rho_n f$ to $S\amalg_A\rho_n X\to S\amalg_A\rho_n Q$.
This is a pushout in $\Catn{n}$ by pushout pasting \cite[{Proposition~7.6.2.40, \href{https://kerodon.net/tag/03FZ}{Tag\nobreakspace 03FZ}}]{Lur18}, so the square is a pushout in $\Mol_n^+$ by \lk{section*.806}{Lemma\nobreakspace 8.1.10\null \nobreakspace\textup{{\textup  {(i)}}\null }}.
\end{proof}

\begin{corollary}[For $n\leq2$ every mixed span has a pushout]
\label{cor:actnec-mixed-pushouts-low-dimension}
For $n\in\{1,2\}$, every mixed span $Y\xleftarrow{j}X\xactto[f]Q$ in $\Mol_n^+$ admits a pushout square with active right leg and inert bottom leg, preserved by $\rho_n$.
\end{corollary}
\begin{proof}[prf:actnec-mixed-pushouts-low-dimension]
By \lk{section*.800}{Lemma\nobreakspace 8.1.4\null \nobreakspace\textup{{\textup  {(ii)}}\null }}, $f$ is computadic through dimension $r=0$; for $n\leq2$ the monicity range $0<d\leq n-2$ of \lk{hypothesis.8.1.12}{Hypothesis\nobreakspace 8.1.12\null } is empty, so \lk{section*.814}{Theorem\nobreakspace 8.1.15\null \nobreakspace\textup{{\textup  {(i)}}\null }} applies.
\end{proof}

\section{Substitution diagrams, reduced cylinders, and identity extension}\label{sec:actnec-substitution-diagrams}

We construct a simplicial left adjoint $L_\bullet$ from unframed substitution diagrams to $\Nest_{n,\bullet}$ (\lk{proposition.8.2.6}{Proposition\nobreakspace 8.2.6\null }).
It gives a criterion for extending functors on free categories to occurrence categories (\lk{corollary.8.2.12}{Corollary\nobreakspace 8.2.12\null }).
For $n\geq2$, occurrence extension (\lk{construction.8.2.8}{Construction\nobreakspace 8.2.8\null }) of a pointwise pushout of reduced lax Gray cylinders (\lk{construction.8.2.18}{Construction\nobreakspace 8.2.18\null }, \lk{lemma.8.2.34}{Lemma\nobreakspace 8.2.34\null }) yields the fully faithful identity-extension functors $J_{n-1}^n\colon\Mol_{n-1}^+\hookrightarrow\Mol_n^+$ (\lk{construction.8.2.35}{Construction\nobreakspace 8.2.35\null }, \lk{proposition.8.2.36}{Proposition\nobreakspace 8.2.36\null }).

\begin{construction}[Diagonally marked diagrams]
\label{con:actnec-diagonally-marked-diagrams}
Let $n\geq1$.
For each $b\geq0$, write $D_b=\{(l,l):0\leq l\leq b\}\hookrightarrow T_b$ for the diagonal of $T_b$ (\lk{definition.7.1.27}{Definition\nobreakspace 7.1.27\null }), and define the simplicial $\infty$-category of \emph{diagonally marked $T_\bullet$-diagrams} by
\[
  \Fun^{\mathrm{diag}\text{-}\mathrm{mol}}(T_\bullet,\Catn{n})
  =\Fun(T_\bullet,\Catn{n})\mathop{\times}_{\Fun(D_\bullet,\Catn{n})}\Fun(D_\bullet,\Mol_n)
  \in\Fun(\Delta^{\op},\widehat{\Cat}_\infty).
\]
\end{construction}

\begin{definition}[Unframed and molecular substitution diagrams]
\label{def:actnec-unframed-molecular-diagrams}
Let $n\geq1$, and let $\Fun^{\mathrm{diag}\text{-}\mathrm{mol}}(T_\bullet,\Catn{n})$ be as in \lk{construction.8.2.1}{Construction\nobreakspace 8.2.1\null }.
Define two full simplicial subcategories $\Nest_{n,\bullet}^{\mathrm{unfr}},\Nest_{n,\bullet}^{\mathrm{mol}}\hookrightarrow\Fun^{\mathrm{diag}\text{-}\mathrm{mol}}(T_\bullet,\Catn{n})$ as follows:
\begin{enumerate}[label=\textup{(\arabic*)}]
  \item\ilb{item:actnec-unframed-molecular-diagrams-unframed}
  A diagram $G\in\Fun^{\mathrm{diag}\text{-}\mathrm{mol}}(T_b,\Catn{n})$ is an \emph{unframed substitution diagram}, written $G\in\Nest_{n,b}^{\mathrm{unfr}}$, if it satisfies \lk{section*.666}{\textup{{\textup  {(1)}}\null }} and \lk{section*.668}{\textup{{\textup  {(3)}}\null }} of \lk{definition.7.1.26}{Definition\nobreakspace 7.1.26\null } together with \textup{(D2')}: each $G(l,l)$ is an $n$-atom, and for every $-1\leq r\leq l\leq b$ ($l\geq0$), $G(r,l)\in\Free_n$ and $G(l,l)\to G(r,l)$ is active and computadic through dimension $\max(0,n-2)$ (\lk{definition.8.1.3}{Definition\nobreakspace 8.1.3\null }).
  \item\ilb{item:actnec-unframed-molecular-diagrams-molecular}
  A diagram $M\in\Fun^{\mathrm{diag}\text{-}\mathrm{mol}}(T_b,\Catn{n})$ is a \emph{molecular substitution diagram}, written $M\in\Nest_{n,b}^{\mathrm{mol}}$, if it satisfies \lk{section*.666}{\textup{{\textup  {(1)}}\null }} and \lk{section*.668}{\textup{{\textup  {(3)}}\null }} of \lk{definition.7.1.26}{Definition\nobreakspace 7.1.26\null } together with \textup{(M2)}: for every $-1\leq r\leq l\leq b$ ($l\geq0$), $M(r,l)\in\Free_n$ and $M(l,l)\to M(r,l)$ is active and induces an equivalence $\partial M(l,l)\xrightarrow{\simeq}\partial M(r,l)$ in $\partial\Mol_n$ (with the pushed-forward mark on $M(r,l)$).
\end{enumerate}
Write $\Nest_{n,\bullet}^{\mathrm{all}}\hookrightarrow\Fun^{\mathrm{diag}\text{-}\mathrm{mol}}(T_\bullet,\Catn{n})$ for the full simplicial subcategory spanned in degree $b$ by the objects of $\Nest_{n,b}^{\mathrm{unfr}}$ and of $\Nest_{n,b}^{\mathrm{mol}}$.
\end{definition}

\begin{lemma}[Frames are computadic below the top dimension]
\label{lem:actnec-frames-computadic}
Let $n\geq1$, and let $t\colon(A,a)\to(Y,y)$ be a morphism of $\Mol_n$ whose underlying functor is a frame (\lk{definition.7.1.2}{Definition\nobreakspace 7.1.2\null }).
Then $t$, viewed as an active morphism of $\Mol_n^+$ (\lk{theorem.7.1.41}{Theorem\nobreakspace 7.1.41\null }), is computadic through dimension~$r$ for every $0\leq r\leq n-1$ (\lk{definition.8.1.3}{Definition\nobreakspace 8.1.3\null }).
\end{lemma}
\begin{proof}[prf:actnec-frames-computadic]
The span $A\xleftarrow{\id}A\xrightarrow{t}Y$ is a substitution span (\lk{definition.7.1.3}{Definition\nobreakspace 7.1.3\null }), so \lk{proposition.7.1.8}{Proposition\nobreakspace 7.1.8\null } shows that the composite of $t$ with the truncation inclusion $\iota_A\colon A_{\leq n-1}\to A$ is inert.
Since $r\leq n-1$, the functor $(\iota_A)_{\leq r}$ is an equivalence (\lk{section*.72}{Lemma\nobreakspace 1.1.29\null \nobreakspace\textup{{\textup  {(iii)}}\null }}).
Hence $t_{\leq r}\simeq(t\iota_A)_{\leq r}\circ(\iota_A)_{\leq r}^{-1}$ is inert in $\Catn{r}$ (\lk{section*.93}{Lemma\nobreakspace 1.2.17\null \nobreakspace\textup{{\textup  {(i)}}\null }}).
\end{proof}

\begin{lemma}[Substitution diagram categories are well defined and essentially small]
\label{lem:actnec-substitution-diagram-categories}
Let $n\geq1$.
The simplicial $\infty$-category $\Fun^{\mathrm{diag}\text{-}\mathrm{mol}}(T_\bullet,\Catn{n})$ of \lk{construction.8.2.1}{Construction\nobreakspace 8.2.1\null } is well defined.
Moreover, $\Nest_{n,\bullet}$ embeds as a full simplicial subcategory of $\Nest_{n,\bullet}^{\mathrm{unfr}}\cap\Nest_{n,\bullet}^{\mathrm{mol}}$, and the full simplicial subcategories $\Nest_{n,\bullet}$, $\Nest_{n,\bullet}^{\mathrm{unfr}}$, $\Nest_{n,\bullet}^{\mathrm{mol}}$, and $\Nest_{n,\bullet}^{\mathrm{all}}$ (\lk{definition.8.2.2}{Definition\nobreakspace 8.2.2\null }) are essentially small and lie in $\Fun(\Delta^{\op},\CatInf)$.
\end{lemma}
\begin{proof}[prf:actnec-substitution-diagram-categories]
Every $\theta\colon[b]\to[b']$ in $\Delta$ fixes $-1$ and maps $D_b$ into $D_{b'}$, so $\Fun^{\mathrm{diag}\text{-}\mathrm{mol}}(T_\bullet,\Catn{n})\in\Fun(\Delta^{\op},\widehat{\Cat}_\infty)$ is well defined.
Since $\theta$ sends every triple $-1\leq r\leq l\leq s\leq b$ with $l\geq0$ to such a triple, restriction along $T_\theta$ preserves the conditions of \lk{definition.8.2.2}{Definition\nobreakspace 8.2.2\null }, and $\Nest_{n,\bullet}^{\mathrm{unfr}}$, $\Nest_{n,\bullet}^{\mathrm{mol}}$, and $\Nest_{n,\bullet}^{\mathrm{all}}$ are full simplicial subcategories.

Let $F\in\Nest_{n,b}$.
By \lk{section*.667}{Definition\nobreakspace 7.1.26\null \nobreakspace\textup{{\textup  {(2)}}\null }}, each $F(l,l)\to F(r,l)$ is a frame.
It is therefore an active morphism of $\Mol_n$ that induces an equivalence of profiles and is computadic through dimension $\max(0,n-2)$ (\lk{definition.7.1.2}{Definition\nobreakspace 7.1.2\null }, \lk{lemma.8.2.3}{Lemma\nobreakspace 8.2.3\null }).
Hence $F$ satisfies \textup{(D2')} and \textup{(M2)}.
By \lk{section*.654}{Lemma\nobreakspace 7.1.19\null \nobreakspace\textup{{\textup  {(ii)}}\null }}, morphisms in $\Fun^{\mathrm{diag}\text{-}\mathrm{mol}}(T_b,\Catn{n})$ between objects of $\Nest_{n,b}$ are the natural transformations preserving the top generating cells on $D_b$, so $\Nest_{n,\bullet}$ embeds fully into $\Nest_{n,\bullet}^{\mathrm{unfr}}\cap\Nest_{n,\bullet}^{\mathrm{mol}}$.

Let $\cU\hookrightarrow\Catn{n}$ be the full subcategory spanned by the underlying categories of $n$-molecules.
It is essentially small \cite[{Proposition~4.9.7.7, \href{https://kerodon.net/tag/03TW}{Tag\nobreakspace 03TW}}]{Lur18}, because $\Mol_n$ is essentially small (\lk{corollary.3.1.17}{Corollary\nobreakspace 3.1.17\null }) and the presentable $\infty$-category $\Catn{n}$ (\lk{convention.1.1.7}{Convention\nobreakspace 1.1.7\null }) is locally small (\cite[{Proposition~9.4.7.2, \href{https://kerodon.net/tag/06K7}{Tag\nobreakspace 06K7}}]{Lur18}, \cite[{Remark~9.4.7.14, \href{https://kerodon.net/tag/06KK}{Tag\nobreakspace 06KK}}]{Lur18}).
Every value $G(r,s)$ of a diagram $G\in\Nest_{n,b}^{\mathrm{all}}$ underlies an $n$-molecule, so all four categories are in degree $b$ full subcategories of
\[
  \Fun(T_b,\cU)\mathop{\times}_{\Fun(D_b,\cU)}\Fun(D_b,\Mol_n),
\]
which is essentially small since $T_b$ and $D_b$ are finite.
\end{proof}

\begin{lemma}[A criterion for maps local against molecular substitution diagrams]
\label{lem:actnec-molecular-localization-criterion}
Let $n\geq1$, $b\geq0$, $K\in\Nest_{n,b}$, and let $\zeta\colon G\to K$ be a morphism in $\Fun^{\mathrm{diag}\text{-}\mathrm{mol}}(T_b,\Catn{n})$ (\lk{construction.8.2.1}{Construction\nobreakspace 8.2.1\null }).
Suppose that:
\begin{enumerate}[label=\textup{(\arabic*)}]
  \item\ilb{item:actnec-molecular-localization-criterion-d1}
  $G$ satisfies~\lk{section*.666}{\textup{{\textup  {(1)}}\null }} of \lk{definition.7.1.26}{Definition\nobreakspace 7.1.26\null } with $n$-atoms on $D_b$ (endowing each $G(r,l)$ with the pushed-forward mark from $G(l,l)$);
  \item\ilb{item:actnec-molecular-localization-criterion-top}
  $\zeta_{-1,s}\colon G(-1,s)\to K(-1,s)$ is an equivalence for every $0\leq s\leq b$;
  \item\ilb{item:actnec-molecular-localization-criterion-pushout}
  $K(l-1,l)\simeq G(l-1,l)\amalg_{G(l-1,l-1)}K(l-1,l-1)$ in $\Catn{n}$ for every $1\leq l\leq b$.
\end{enumerate}
Then for every $M\in\Nest_{n,b}^{\mathrm{mol}}$ (\lk{definition.8.2.2}{Definition\nobreakspace 8.2.2\null }), precomposition with $\zeta$ induces an equivalence
\[
  \zeta^*\colon\Map_{\Fun^{\mathrm{diag}\text{-}\mathrm{mol}}(T_b,\Catn{n})}(K,M)
  \xrightarrow{\ \simeq\ }
  \Map_{\Fun^{\mathrm{diag}\text{-}\mathrm{mol}}(T_b,\Catn{n})}(G,M).
\]
\end{lemma}
\begin{proof}[prf:actnec-molecular-localization-criterion]
Because $G$, $K$, and $M$ all satisfy~\lk{section*.666}{\textup{{\textup  {(1)}}\null }} of \lk{definition.7.1.26}{Definition\nobreakspace 7.1.26\null }, \lk{section*.669}{Lemma\nobreakspace 7.1.29\null \nobreakspace\textup{{\textup  {(i)}}\null }} identifies both mapping spaces with mapping spaces of restrictions to the zigzag $Z_b$.
We induct on $b\geq0$.

\emph{Base case $b=0$.}
Write $t_0^X\colon A_0^X\to Y_0^X$ for $X(0,0)\to X(-1,0)$ ($X\in\{G,K\}$, with pushed-forward mark on $Y_0^X$) and $q_0^M\colon C_0^M\actto W_0^M$ for $M(0,0)\actto M(-1,0)$.
Because these arrows preserve marks, the same pullback pasting as in \lk{section*.654}{Lemma\nobreakspace 7.1.19\null \nobreakspace\textup{{\textup  {(ii)}}\null }} identifies
\[
  \Map_{\Fun^{\mathrm{diag}\text{-}\mathrm{mol}}(Z_0,\Catn{n})}\bigl(X|_{Z_0},M|_{Z_0}\bigr)
  \;\simeq\;
  \Map_{\Fun([1],(\Catn{n})_{c_n/})}(t_0^X,q_0^M).
\]
Since $A_0^X$ is an $n$-atom, $\Mol_n\hookrightarrow(\Catn{n})_{c_n/}$ is full, and $\partial q_0^M\colon\partial C_0^M\xrightarrow{\simeq}\partial W_0^M$ by~\textup{(M2)}, the adjunction $\At\dashv\partial$ (\lk{theorem.3.3.3}{Theorem\nobreakspace 3.3.3\null }) gives the equivalence
\[
  (q_0^M)_*\colon\Map_{\Mol_n}(A_0^X,C_0^M)\xrightarrow{\ \simeq\ }\Map_{\Mol_n}(A_0^X,W_0^M),
\]
and hence $\Map_{(\Catn{n})_{c_n/}}(A_0^X,C_0^M)\xrightarrow{\simeq}\Map_{(\Catn{n})_{c_n/}}(A_0^X,W_0^M)$.
Therefore
\[
  \ev_{(-1,0)}\colon\Map_{\Fun([1],(\Catn{n})_{c_n/})}(t_0^X,q_0^M)\xrightarrow{\ \simeq\ }\Map_{(\Catn{n})_{c_n/}}(Y_0^X,W_0^M)
\]
is an equivalence.
Since $\zeta_{-1,0}$ is an equivalence preserving marks, $\zeta^*$ is an equivalence at $b=0$.

\emph{Inductive step $b\geq1$.}
Decompose $Z_b=Z_{b-1}\amalg_{\{(b-1,b-1)\}}\Lambda_b$ with $\Lambda_b=\{(b-1,b-1)\to(b-1,b)\leftarrow(b,b)\}$, and set $S_b^X=X(b-1,b)$ (with the pushed-forward mark from $X(b,b)$) and $u_b^X\colon X(b-1,b-1)\to S_b^X$ for $X\in\{K,G,M\}$.
By the $b=0$ calculation on $(b,b)\to(b-1,b)$, for every morphism $h\colon K|_{Z_{b-1}}\to M|_{Z_{b-1}}$ with component $h_{b-1}^K=h_{b-1}\colon K(b-1,b-1)\to M(b-1,b-1)$ and pullback $h_{b-1}^G=h_{b-1}\circ\zeta_{b-1,b-1}$, the fibre over $h$ (respectively $h\circ\zeta|_{Z_{b-1}}$) is
\[
  \Map_{(\Catn{n})_{c_n/}}(S_b^X,S_b^M)\mathop{\times}_{\Map_{\Catn{n}}(S_b^X,S_b^M)}\fib_{u_b^M\circ h_{b-1}^X}\bigl((u_b^X)^*\bigr)
  \qquad(X\in\{K,G\}).
\]
Since $S_b^K\simeq S_b^G\amalg_{G(b-1,b-1)}K(b-1,b-1)$ in $\Catn{n}$, precomposition with $\zeta_{b-1,b}$ is an equivalence on the fibre factor.
Moreover, because $\zeta_{b-1,b}\colon S_b^G\to S_b^K$ preserves marks, the square
\[
  \dg{105}{263.15396pt}{33.06915pt}{31.44812pt}
\]
is cartesian.
Hence $\zeta^*$ induces an equivalence on the $\Lambda_b$-fibres over $h$.
By the induction hypothesis, $\zeta^*$ is an equivalence on $Z_{b-1}$, and therefore $\zeta^*$ is an equivalence.
\end{proof}

\begin{proposition}[Molecular substitution diagrams are simplicially reflective]
\label{prop:actnec-molecular-reflection}
Let $n\geq1$, with the essentially small simplicial $\infty$-categories $\Nest_{n,\bullet}^{\mathrm{unfr}}$, $\Nest_{n,\bullet}^{\mathrm{mol}}$, and $\Nest_{n,\bullet}^{\mathrm{all}}$ of \lk{definition.8.2.2}{Definition\nobreakspace 8.2.2\null } and \lk{lemma.8.2.4}{Lemma\nobreakspace 8.2.4\null }.
\begin{enumerate}[label=\textup{(\roman*)}]
  \item\ilb{item:actnec-molecular-reflection-adjoint}
  The full inclusion $\Nest_{n,\bullet}^{\mathrm{mol}}\hookrightarrow\Nest_{n,\bullet}^{\mathrm{all}}$ admits a simplicial left adjoint $L_\bullet^{\mathrm{mol}}\colon\Nest_{n,\bullet}^{\mathrm{all}}\to\Nest_{n,\bullet}^{\mathrm{mol}}$ in $\Fun(\Delta^{\op},\CatInf)$ restricting on $\Nest_{n,\bullet}^{\mathrm{unfr}}$ to a simplicial left adjoint $L_\bullet\colon\Nest_{n,\bullet}^{\mathrm{unfr}}\to\Nest_{n,\bullet}$ of $\Nest_{n,\bullet}\hookrightarrow\Nest_{n,\bullet}^{\mathrm{unfr}}$.
  \item\ilb{item:actnec-molecular-reflection-unit}
  For every $G\in\Nest_{n,b}^{\mathrm{unfr}}$, the reflection unit $\eta_G\colon G\to L_b(G)$ is an equivalence on $(-1,s)$ ($0\leq s\leq b$), sends $(l,l)$ to the unique active map $\alpha_l\colon G(l,l)\actto\At(\partial G(-1,l))$ over $G(-1,l)$, and satisfies
  \[
    L_b(G)(r,s)\;\simeq\;G(r,s)\mathop{\amalg}_{G(r,r)}\At\bigl(\partial G(-1,r)\bigr)
    \qquad(0\leq r\leq s\leq b).
  \]
\end{enumerate}
\end{proposition}
\begin{proof}[prf:actnec-molecular-reflection]
We construct $\eta_G\colon G\to\widetilde G\in\Nest_{n,b}$ for each $G\in\Nest_{n,b}^{\mathrm{unfr}}$ (Step~1), show that every simplicial restriction $T_\theta^*(\eta_G)$ is local against molecular substitution diagrams (Step~2), and straighten the resulting left adjoint over $\Delta^{\op}$ (Step~3).

\emph{Step~1: the unit $\eta_G\colon G\to\widetilde G$.}
Fix $b\geq0$ and $G\in\Nest_{n,b}^{\mathrm{unfr}}$, and write $t_l\colon G(l,l)\actto G(l-1,l)$ ($0\leq l\leq b$) and $u_l\colon G(l-1,l-1)\inertto G(l-1,l)$ ($1\leq l\leq b$) for its zigzag maps.
For each $0\leq l\leq b$, put $\widetilde A_l=\At(\partial G(-1,l))\in\Mol_n$.
By $\At\dashv\partial$ (\lk{theorem.3.3.3}{Theorem\nobreakspace 3.3.3\null }), the active map $G(l,l)\actto G(-1,l)$ factors uniquely through the counit frame $\varepsilon_{G(-1,l)}\colon\widetilde A_l\actto G(-1,l)$ via a map $\alpha_l\colon G(l,l)\to\widetilde A_l$ in $\Mol_n$, which is active by left cancellation (\lk{section*.86}{Proposition\nobreakspace 1.2.15\null \nobreakspace\textup{{\textup  {(iv)}}\null }}).
Both $\varepsilon_{G(-1,l)}$ and $G(l,l)\actto G(-1,l)$ are computadic through dimension $\max(0,n-2)$, by \lk{lemma.8.2.3}{Lemma\nobreakspace 8.2.3\null } and by~\textup{(D2')}, so right cancellation (\lk{section*.86}{Proposition\nobreakspace 1.2.15\null \nobreakspace\textup{{\textup  {(iv)}}\null }}) shows that $\alpha_l$ is also computadic through dimension $\max(0,n-2)$.

For each $1\leq l\leq b$, the inert map $u_l$ out of the $n$-atom $G(l-1,l-1)$ realizes a computad map and lifts to $\Mol_n^+$ (\lk{theorem.2.6.2}{Theorem\nobreakspace 2.6.2\null }, \lk{section*.736}{Proposition\nobreakspace 7.2.38\null \nobreakspace\textup{{\textup  {(i)}}\null }}), so \lk{proposition.8.1.13}{Proposition\nobreakspace 8.1.13\null } at $r=\max(0,n-2)$ shows that the pushout in $\Catn{n}$
\[
  \widetilde S_l=G(l-1,l)\mathop{\amalg}_{G(l-1,l-1)}\widetilde A_{l-1}
\]
is an $n$-molecule with active leg $\beta_l\colon G(l-1,l)\actto\widetilde S_l$ and inert leg $\widetilde u_l\colon\widetilde A_{l-1}\inertto\widetilde S_l$.
Pushout pasting with~\lk{section*.666}{\textup{{\textup  {(1)}}\null }} of \lk{definition.7.1.26}{Definition\nobreakspace 7.1.26\null } gives
\[
  \widetilde S_l\mathop{\amalg}_{\widetilde A_{l-1}}G(-1,l-1)
  \;\simeq\;G(l-1,l)\mathop{\amalg}_{G(l-1,l-1)}G(-1,l-1)
  \;\simeq\;G(-1,l).
\]
Hence $(\widetilde S_l\xleftarrow{\widetilde u_l}\widetilde A_{l-1}\xactto[\varepsilon]G(-1,l-1))$ is a substitution span with pushout $G(-1,l)$ (\lk{definition.7.1.3}{Definition\nobreakspace 7.1.3\null }), and \lk{section*.635}{Proposition\nobreakspace 7.1.10\null \nobreakspace\textup{{\textup  {(ii)}}\null }} yields $\partial\widetilde S_l\xrightarrow{\simeq}\partial G(-1,l)$.
By $\At\dashv\partial$ (\lk{theorem.3.3.3}{Theorem\nobreakspace 3.3.3\null }), maps of $\Mol_n$ from an $n$-atom to $G(-1,l)$ lift uniquely to $\widetilde S_l$.
The lift of $\varepsilon_{G(-1,l)}$ is a frame $\widetilde t_l\colon\widetilde A_l\actto\widetilde S_l$, and $\widetilde t_l\circ\alpha_l\simeq\beta_l\circ t_l$ since both lift $G(l,l)\actto G(-1,l)$.
For $l=0$, put $\widetilde S_0=G(-1,0)$, $\beta_0=\id$, and $\widetilde t_0=\varepsilon_{G(-1,0)}$.

Left Kan extending the resulting zigzag from $Z_b$ to $T_b$ (\lk{lemma.7.1.29}{Lemma\nobreakspace 7.1.29\null }\lk{section*.669}{\textup{{\textup  {(i)}}\null }}--\lk{section*.670}{\textup{{\textup  {(ii)}}\null }}) produces $\widetilde G\in\Nest_{n,b}$ and a morphism $\eta_G\colon G\to\widetilde G$ in $\Fun^{\mathrm{diag}\text{-}\mathrm{mol}}(T_b,\Catn{n})$ with components $\alpha_l$ at $(l,l)$ and $\beta_l$ at $(l-1,l)$.
For $-1\leq r<s\leq b$ with $s\geq1$, condition~\lk{section*.666}{\textup{{\textup  {(1)}}\null }} for $\widetilde G$ and the definition of $\widetilde S_s$ give
\[
  \widetilde G(r,s)
  \;\simeq\;\widetilde G(r,s-1)\mathop{\amalg}_{\widetilde A_{s-1}}\widetilde S_s
  \;\simeq\;\widetilde G(r,s-1)\mathop{\amalg}_{G(s-1,s-1)}G(s-1,s).
\]
Comparing with condition~\lk{section*.666}{\textup{{\textup  {(1)}}\null }} for $G$, induction on $s$ from $\widetilde G(-1,0)=G(-1,0)$ and $\widetilde G(r,r)=\widetilde A_r$ shows that $\eta_{-1,s}$ is an equivalence for every $0\leq s\leq b$ and that
\[
  \widetilde G(r,s)\;\simeq\;G(r,s)\mathop{\amalg}_{G(r,r)}\widetilde A_r
  \qquad(0\leq r\leq s\leq b).
\]

\emph{Step~2: $T_\theta^*(\eta_G)$ is local against $\Nest_{n,b}^{\mathrm{mol}}$ for every $\theta\colon[b]\to[b']$.}
For $G\in\Nest_{n,b'}^{\mathrm{mol}}$ outside $\Nest_{n,b'}^{\mathrm{unfr}}$, put $\widetilde G=G$ and $\eta_G=\id_G$; then $T_\theta^*(\eta_G)$ is an identity.
Let $G\in\Nest_{n,b'}^{\mathrm{unfr}}$.
The diagram $T_\theta^*G$ has $n$-atoms on $D_b$ and satisfies~\lk{section*.666}{\textup{{\textup  {(1)}}\null }}, and $T_\theta^*\widetilde G\in\Nest_{n,b}$.
Since $\theta(-1)=-1$, the components of $T_\theta^*(\eta_G)$ at $(-1,s)$ are equivalences.
The stepwise pushout property of $T_\theta^*(\eta_G)$ at $(l-1,l)$ is the last formula of Step~1 at $(\theta(l-1),\theta(l))$.
Hence \lk{lemma.8.2.5}{Lemma\nobreakspace 8.2.5\null } applies to $T_\theta^*(\eta_G)$.

\emph{Step~3: the simplicial left adjoint.}
Unstraighten $\Nest_{n,\bullet}^{\mathrm{mol}}\hookrightarrow\Nest_{n,\bullet}^{\mathrm{all}}$ (\cite[{Theorem~3.2.0.1}]{Lur09}) to a full inclusion $\cF^{\mathrm{mol}}\hookrightarrow\cF^{\mathrm{all}}$ of cocartesian fibrations over $\Delta^{\op}$.
For $G$ over $[b']$ and $M\in\Nest_{n,b}^{\mathrm{mol}}$, the space $\Map_{\cF^{\mathrm{all}}}(G,M)$ is the disjoint union over $\theta\colon[b]\to[b']$ of the spaces $\Map_{\Nest_{n,b}^{\mathrm{all}}}(T_\theta^*G,M)$ \cite[{dual of Proposition~5.1.3.11, \href{https://kerodon.net/tag/01U8}{Tag\nobreakspace 01U8}}]{Lur18}.
By Step~2, $\eta_G\colon G\to\widetilde G$ is therefore an $\cF^{\mathrm{mol}}$-localization of $G$.
Hence the inclusion has a left adjoint $L^{\mathrm{mol}}\colon\cF^{\mathrm{all}}\to\cF^{\mathrm{mol}}$ with unit $\eta$ \cite[{Proposition~6.2.2.19, \href{https://kerodon.net/tag/02FA}{Tag\nobreakspace 02FA}}]{Lur18}, and unit and counit are vertical over $\Delta^{\op}$.
By Step~2, $T_\theta^*(\eta_G)\colon T_\theta^*G\to T_\theta^*\widetilde G$ is also an $\cF^{\mathrm{mol}}$-localization, so the comparison $T_\theta^*L^{\mathrm{mol}}(G)\to L^{\mathrm{mol}}(T_\theta^*G)$ is an equivalence and $L^{\mathrm{mol}}$ preserves cocartesian edges.
The unit and counit then define maps $\cF^{\mathrm{all}}\times[1]\to\cF^{\mathrm{all}}$ and $\cF^{\mathrm{mol}}\times[1]\to\cF^{\mathrm{mol}}$ over $\Delta^{\op}$ that preserve cocartesian edges.
Straightening yields the simplicial left adjoint $L_\bullet^{\mathrm{mol}}$.
Since $\widetilde G\in\Nest_{n,b}$ for $G\in\Nest_{n,b}^{\mathrm{unfr}}$, it restricts to $L_\bullet\colon\Nest_{n,\bullet}^{\mathrm{unfr}}\to\Nest_{n,\bullet}$, whose unit is the $\eta_G$ of Step~1.
\end{proof}

\begin{lemma}[Squares with an ordinal parameter]
\label{lem:actnec-squares-ordinal-parameter}
Let $(\cC,L,R)\in\CatInf^{\mathrm{OFS}}$ (\lk{notation.7.1.36}{Notation\nobreakspace 7.1.36\null }), let $k\geq0$, and write $\mathrm{all}$ and $\mathrm{eq}$ for the classes of all arrows and of all identities of $[k]$.
Then $(\cC\times[k],L\times\mathrm{all},R\times\mathrm{eq})\in\CatInf^{\mathrm{OFS}}$, and there is an equivalence
\[
  \operatorname{Sq}\bigl(\cC\times[k],L\times\mathrm{all},R\times\mathrm{eq}\bigr)[a,b]
  \;\simeq\;
  \operatorname{Sq}(\cC,L,R)[a,b]\times\operatorname{Hom}_\Delta([a],[k]),
\]
natural in $(\cC,L,R)$ and in $[a],[b],[k]\in\Delta$.
\end{lemma}
\begin{proof}[prf:actnec-squares-ordinal-parameter]
Every arrow of $[k]$ factors uniquely as itself followed by an identity, so $(\mathrm{all},\mathrm{eq})$ is an orthogonal factorization system on $[k]$.
Factorizations and spaces of fillers in $\cC\times[k]$ are the products of those in $\cC$ and $[k]$, which proves the first claim.
By \lk{definition.7.1.38}{Definition\nobreakspace 7.1.38\null }, the squares of the product are pairs of squares of the factors.
A grid $[a]\times[b]\to[k]$ whose vertical edges are identities factors uniquely through the projection $[a]\times[b]\to[a]$.
\end{proof}

\begin{construction}[Extension of simplicial functors to occurrence categories]
\label{con:actnec-occurrence-extension}
Let $i,n\geq1$ and $k\geq0$, and let $H\colon\Nest_{i,\bullet}\to\Fun([k],\Nest_{n,\bullet}^{\mathrm{unfr}})$ be a simplicial functor in $\Fun(\Delta^{\op},\CatInf)$ (\lk{lemma.8.2.4}{Lemma\nobreakspace 8.2.4\null }), where $\Fun([k],-)$ is applied degreewise.
Composition with the simplicial reflection $L_\bullet\colon\Nest_{n,\bullet}^{\mathrm{unfr}}\to\Nest_{n,\bullet}$ of \lk{proposition.8.2.6}{Proposition\nobreakspace 8.2.6\null } gives the simplicial functor
\[
  \Nest_{i,\bullet}\times[k]\longrightarrow\Nest_{n,\bullet},
  \qquad
  (F,t)\longmapsto L_\bullet\bigl(H(F)(t)\bigr).
\]
Applying $\Map([a],-)$ for $[a]\in\Delta$ turns it, under \lk{corollary.7.1.46}{Corollary\nobreakspace 7.1.46\null } and \lk{lemma.8.2.7}{Lemma\nobreakspace 8.2.7\null }, into a morphism
\[
  \operatorname{Sq}\bigl(\Mol_i^+\times[k],\Act\times\mathrm{all},\Inert\times\mathrm{eq}\bigr)
  \longrightarrow
  \operatorname{Sq}\bigl(\Mol_n^+,\Act,\Inert\bigr)
\]
in $\mathsf{DblCat}^{\mathrm{OF}}_\infty$.
Under the equivalence $\operatorname{Sq}\colon\CatInf^{\mathrm{OFS}}\xrightarrow{\simeq}\mathsf{DblCat}^{\mathrm{OF}}_\infty$ of \lk{proposition.A.2.3}{Proposition\nobreakspace A.2.3\null }, this defines a functor
\[
  H^+\colon\Mol_i^+\times[k]\longrightarrow\Mol_n^+,
\]
natural in $[k]\in\Delta$.
We use three cases.
\begin{enumerate}[label=\textup{(\arabic*)}]
  \item\ilb{item:actnec-occurrence-extension-functor}
  For $k=0$, a simplicial functor $\widehat\Phi\colon\Nest_{i,\bullet}\to\Nest_{n,\bullet}^{\mathrm{unfr}}$ gives a functor $\widehat\Phi^+\colon\Mol_i^+\to\Mol_n^+$.
  \item\ilb{item:actnec-occurrence-extension-transformation}
  For $k=1$, a simplicial natural transformation $\alpha\colon\Nest_{i,\bullet}\to\Fun([1],\Nest_{n,\bullet}^{\mathrm{unfr}})$ from $\widehat\Phi_0$ to $\widehat\Phi_1$ gives a natural transformation $\alpha^+\colon\widehat\Phi_0^+\Rightarrow\widehat\Phi_1^+$ in $\Fun(\Mol_i^+,\Mol_n^+)$.
  \item\ilb{item:actnec-occurrence-extension-triangle}
  For $k=2$, a simplicial functor $\Nest_{i,\bullet}\to\Fun([2],\Nest_{n,\bullet}^{\mathrm{unfr}})$ gives a commuting triangle in $\Fun(\Mol_i^+,\Mol_n^+)$ whose edges are the extensions of its three restrictions along $[1]\to[2]$.
\end{enumerate}
\end{construction}

\begin{lemma}[Properties of simplicial occurrence extensions]
\label{lem:actnec-occurrence-extension-properties}
Let $i,n\geq1$ and $k\geq0$, let $H\colon\Nest_{i,\bullet}\to\Fun([k],\Nest_{n,\bullet}^{\mathrm{unfr}})$ be a simplicial functor, and let $H^+$, $\widehat\Phi^+$, and $\alpha^+$ be as in \lk{construction.8.2.8}{Construction\nobreakspace 8.2.8\null }.
\begin{enumerate}[label=\textup{(\roman*)}]
  \item\ilb{item:actnec-occurrence-extension-properties-classes}
  $H^+$ sends $\Act\times\mathrm{all}$ to $\Act$ and $\Inert\times\mathrm{eq}$ to $\Inert$.
  In particular, $\widehat\Phi^+$ preserves active and inert morphisms, and $\alpha^+$ is objectwise active.
  \item\ilb{item:actnec-occurrence-extension-properties-realization}
  The rows $s\mapsto H(F)(t)(-1,s)$ define, as in \lk{construction.7.1.44}{Construction\nobreakspace 7.1.44\null }, a functor $\ev_{(-1,\bullet)}\circ H\colon\Mol_i^+\times[k]\to\Catn{n}$, and $\rho_n\circ H^+\simeq\ev_{(-1,\bullet)}\circ H$ naturally in $[k]$.
  In particular, the component of $\rho_n\alpha^+$ at $P\in\Mol_i\simeq\Nest_{i,0}$ is $\ev_{(-1,0)}(\alpha(P))$.
  \item\ilb{item:actnec-occurrence-extension-properties-active}
  The functor $\widehat\Phi^+|_{\Mol_i}\colon\Mol_i\to\Mol_n$ is the composite of $\widehat\Phi\colon\Nest_{i,0}\to\Nest_{n,0}^{\mathrm{unfr}}$ with
  \[
    E\colon\Nest_{n,0}^{\mathrm{unfr}}\longrightarrow\Mol_n,
    \qquad
    \bigl(t\colon(A,a)\to Y\bigr)\longmapsto\bigl(Y,t(a)\bigr).
  \]
\end{enumerate}
\end{lemma}
\begin{proof}[prf:actnec-occurrence-extension-properties]
\emph{Assertion~\lk{section*.833}{\textup{{\textup  {(i)}}\null }}.}
By \lk{construction.8.2.8}{Construction\nobreakspace 8.2.8\null }, $H^+$ is a morphism in $\CatInf^{\mathrm{OFS}}$.
The component of $\alpha^+$ at $P$ is the image of $(\id_P,0\to1)\in\Act\times\mathrm{all}$.

\emph{Assertion~\lk{section*.834}{\textup{{\textup  {(ii)}}\null }}.}
By \lk{section*.827}{Proposition\nobreakspace 8.2.6\null \nobreakspace\textup{{\textup  {(ii)}}\null }}, the unit $\eta_{H(F)(t)}$ is an equivalence at $(-1,s)$ for every $0\leq s\leq b$, naturally in $F\in\Nest_{i,b}$ and $t\in[k]$.
Hence the rows of $H$ are equivalent to those of $L_\bullet\circ H$, which are the squares of $\rho_n\circ H^+$ by \lk{construction.7.1.44}{Construction\nobreakspace 7.1.44\null }.

\emph{Assertion~\lk{section*.835}{\textup{{\textup  {(iii)}}\null }}.}
Restricted to $\Nest_{n,0}$, the functor $E$ is the equivalence $\Nest_{n,0}\simeq\Mol_n$ of \lk{lemma.7.1.30}{Lemma\nobreakspace 7.1.30\null }.
Under \lk{corollary.7.1.46}{Corollary\nobreakspace 7.1.46\null } and \lk{theorem.7.1.41}{Theorem\nobreakspace 7.1.41\null }, the squares of bidegree $(\bullet,0)$ present the active subcategory, so $\widehat\Phi^+|_{\Mol_i}\simeq E\circ L_0\circ\widehat\Phi$.
The unit induces a natural transformation $E\circ\widehat\Phi\Rightarrow E\circ L_0\circ\widehat\Phi$ whose underlying functors are the components of $\eta$ at $(-1,0)$.
These are equivalences, and $\Mol_n\to\Catn{n}$ is conservative (\lk{definition.3.1.1}{Definition\nobreakspace 3.1.1\null }).
\end{proof}

\begin{definition}[Extendable functors on free categories]
\label{def:actnec-extendable-functors}
Let $i,n\geq1$.
A functor $\phi\colon\Free_i\to\Free_n$ is \emph{extendable} if it satisfies:
\begin{enumerate}[label=\textup{(\arabic*)}]
  \item\ilb{item:actnec-extendable-functors-classes}
  $\phi$ preserves inert pushouts, active morphisms, and inert morphisms;
  \item\ilb{item:actnec-extendable-functors-atoms}
  $\phi$ sends every $i$-atom to an $n$-atom;
  \item\ilb{item:actnec-extendable-functors-frames}
  $\phi$ sends every frame $f\colon A\actto Y$ in $\Mol_i$ to an active morphism computadic through dimension $\max(0,n-2)$ (\lk{definition.8.1.3}{Definition\nobreakspace 8.1.3\null }).
\end{enumerate}
\end{definition}

\begin{construction}[Extendable functors on marked molecules]
\label{con:actnec-extendable-marks}
Let $i,n\geq1$, and let $\phi\colon\Free_i\to\Free_n$ be an extendable functor (\lk{definition.8.2.10}{Definition\nobreakspace 8.2.10\null }).
Let $a_\phi\colon c_n\actto\phi(c_i)$ be the active mark of the $n$-atom $\phi(c_i)$ on the $i$-atom $c_i=\At(\partial c_i)$ (\lk{definition.3.3.1}{Definition\nobreakspace 3.3.1\null }, \lk{lemma.3.4.5}{Lemma\nobreakspace 3.4.5\null }).
Define
\[
  \phi|_{\Mol_i}\colon\Mol_i\longrightarrow\Mol_n,
  \qquad
  (P,p)\longmapsto\bigl(\phi(P),\phi(p)\circ a_\phi\bigr).
\]
\end{construction}

\begin{corollary}[Extendable functors extend to occurrence categories]
\label{cor:actnec-extendable-functor-extension}
Let $i,n\geq1$, and let $\phi\colon\Free_i\to\Free_n$ be an extendable functor (\lk{definition.8.2.10}{Definition\nobreakspace 8.2.10\null }).
Then pointwise application of $\phi$, with $\phi|_{\Mol_i}$ (\lk{construction.8.2.11}{Construction\nobreakspace 8.2.11\null }) on the diagonals, defines a simplicial functor $\phi_*\colon\Nest_{i,\bullet}\to\Nest_{n,\bullet}^{\mathrm{unfr}}$, and \lk{construction.8.2.8}{Construction\nobreakspace 8.2.8\null } yields a functor $\phi^+=(\phi_*)^+\colon\Mol_i^+\to\Mol_n^+$ preserving active and inert morphisms, extending $\phi|_{\Mol_i}$, and satisfying $\rho_n\circ\phi^+\simeq\phi\circ\rho_i$.
\end{corollary}
\begin{proof}[prf:actnec-extendable-functor-extension]
For $F\in\Nest_{i,b}$ and $-1\leq r\leq l\leq s\leq b$ ($l\geq0$), \lk{proposition.7.1.8}{Proposition\nobreakspace 7.1.8\null } writes $F(l,s)\simeq F(l,s)^-\amalg_{F(l,l)_{<i}}F(l,l)$ and $F(r,s)\simeq F(r,l)\amalg_{F(l,l)_{<i}}F(l,s)^-$ as inert pushouts in $\Free_i$.
Pushouts of inert spans of free categories are computed in the ambient $\infty$-category $\Catn{n}$ (\lk{theorem.2.6.2}{Theorem\nobreakspace 2.6.2\null }, \lk{lemma.2.1.7}{Lemma\nobreakspace 2.1.7\null }), so $\phi$ sends both squares to pushouts in $\Catn{n}$.
Cancelling pushouts \cite[{Proposition~7.6.2.40, \href{https://kerodon.net/tag/03FZ}{Tag\nobreakspace 03FZ}}]{Lur18} verifies~\lk{section*.666}{\textup{{\textup  {(1)}}\null }} of \lk{definition.7.1.26}{Definition\nobreakspace 7.1.26\null } for $\phi_*(F)$.
Conditions~\textup{(D2')} and~\lk{section*.668}{\textup{{\textup  {(3)}}\null }} hold by \lk{definition.8.2.10}{Definition\nobreakspace 8.2.10\null }, where $\phi|_{\Mol_i}$ equips the $n$-atom $\phi(F(l,l))$ with its unique active mark (\lk{lemma.3.4.5}{Lemma\nobreakspace 3.4.5\null }).
Hence $\phi_*$ lands in $\Nest_{n,\bullet}^{\mathrm{unfr}}$.

By \lk{lemma.8.2.9}{Lemma\nobreakspace 8.2.9\null }\lk{section*.833}{\textup{{\textup  {(i)}}\null }}--\lk{section*.834}{\textup{{\textup  {(ii)}}\null }}, $\phi^+$ preserves active and inert morphisms and $\rho_n\circ\phi^+\simeq\ev_{(-1,\bullet)}\circ\phi_*\simeq\phi\circ\rho_i$.
By \lk{section*.835}{Lemma\nobreakspace 8.2.9\null \nobreakspace\textup{{\textup  {(iii)}}\null }}, $\phi^+|_{\Mol_i}$ sends the target $(Y,t(a))$ of a frame $t\colon(A,a)\to Y$ to
\[
  \bigl(\phi(Y),\phi(t)\circ\phi(a)\circ a_\phi\bigr)
  \;\simeq\;
  \phi|_{\Mol_i}\bigl(Y,t(a)\bigr),
\]
naturally in $t\in\Nest_{i,0}\simeq\Mol_i$ (\lk{lemma.7.1.30}{Lemma\nobreakspace 7.1.30\null }).
\end{proof}

\begin{lemma}[Computad maps monic on generators realize to inert monomorphisms]
\label{lem:actnec-generator-monic-inert}
Let $n\geq1$, and let $K\to L$ be a computad map in $\Cpd_n$ that is a monomorphism on $\Gen_d$ for every $0\leq d\leq n$.
Then $\Free K\inertto\Free L$ is an inert monomorphism in $\Catn{n}$.
\end{lemma}
\begin{proof}[prf:actnec-generator-monic-inert]
Let $v\colon K\to L$ be the given computad map and put $i=\Free v$, which is inert by \lk{theorem.2.6.2}{Theorem\nobreakspace 2.6.2\null }.
Apply \lk{corollary.2.6.14}{Corollary\nobreakspace 2.6.14\null } with $X=X'=K$, $k=\id_K$, $D=\Free L$, $f=q=i$, $Z=\Free K$ and $g=\id_{\Free K}$; then $h$ is the diagonal $\delta\colon\Free K\to\Free K\times_{\Free L}\Free K$.
The generator square of $v$ is cartesian (\lk{lemma.2.6.6}{Lemma\nobreakspace 2.6.6\null }): $(\Gen_j(v),\gamma_K)\colon\Gen_j(K)\xrightarrow{\simeq}\Gen_j(L)\times_{\Map(c_j,\Free L)}\Map(c_j,\Free K)$.
Since $i_*\gamma_K\simeq\gamma_L\Gen_j(v)$, pullback pasting \cite[{Proposition~7.6.2.40, \href{https://kerodon.net/tag/03FZ}{Tag\nobreakspace 03FZ}}]{Lur18} identifies
\[
  \Gen_j(K)\mathop{\times}_{\Map(c_j,\Free L)}\Map(c_j,\Free K)\simeq\Gen_j(K)\mathop{\times}_{\Gen_j(L)}\Gen_j(K),
\]
and under this identification the map $(\id,\gamma_K)$ of the corollary is the diagonal of $\Gen_j(v)$.
That diagonal is an equivalence because $\Gen_j(v)$ is a monomorphism (\lk{definition.1.1.4}{Definition\nobreakspace 1.1.4\null }, \cite[{Corollary~7.6.2.27, \href{https://kerodon.net/tag/05FT}{Tag\nobreakspace 05FT}}]{Lur18}).
Hence $\delta$ is an equivalence, so $i$ is a monomorphism by the same criterion; it is inert by construction.
\end{proof}

\begin{lemma}[Pointwise monomorphic subobjects assemble into simplicial subdiagrams]
\label{lem:actnec-monomorphic-subdiagrams}
Let $n\geq1$, let $\mathcal X_\bullet\in\Fun(\Delta^{\op},\CatInf)$ be a simplicial $\infty$-category, and let $E\colon\mathcal X_\bullet\to\Fun(T_\bullet,\Catn{n})$ be a simplicial functor.
For every $b\geq0$, $F\in\mathcal X_b$, and $x\in T_b$, let $S(F)(x)\to E(F)(x)$ be a monomorphism in $\Catn{n}$ such that:
\begin{enumerate}[label=\textup{(\arabic*)}]
  \item\ilb{item:actnec-monomorphic-subdiagrams-morphisms}
  for every morphism $(F,x)\to(F',x')$ of $\mathcal X_b\times T_b$, the composite $S(F)(x)\to E(F)(x)\to E(F')(x')$ factors through $S(F')(x')$;
  \item\ilb{item:actnec-monomorphic-subdiagrams-operators}
  for every $\theta\colon[a]\to[b]$ in $\Delta$ and $x\in T_a$, $S(F)(T_\theta x)\simeq S(\theta^*F)(x)$ as subobjects of $E(F)(T_\theta x)\simeq E(\theta^*F)(x)$.
\end{enumerate}
Then these subobjects assemble into a simplicial functor $\mathcal X_\bullet\to\Fun([1],\Fun(T_\bullet,\Catn{n}))$ in $\Fun(\Delta^{\op},\widehat{\Cat}_\infty)$ whose source and target are $S$ and $E$, unique up to contractible choice.
\end{lemma}
\begin{proof}[prf:actnec-monomorphic-subdiagrams]
Fix $b\geq0$, regard $E$ in degree $b$ as a functor $\mathcal X_b\times T_b\to\Catn{n}$, and let $\cP_b\hookrightarrow\Fun([1],\Catn{n})\times_{\ev_1}(\mathcal X_b\times T_b)$ be the full subcategory spanned by the objects $(S(F)(x)\to E(F)(x),(F,x))$.
On mapping spaces, the fibre of the projection $\cP_b\to\mathcal X_b\times T_b$ over $(F,x)\to(F',x')$ is the space of lifts of $S(F)(x)\to E(F')(x')$ through the monomorphism $S(F')(x')\to E(F')(x')$.
This space is nonempty by~\lk{section*.842}{\textup{{\textup  {(1)}}\null }}, hence contractible (\lk{definition.1.1.4}{Definition\nobreakspace 1.1.4\null }).
The projection is therefore an equivalence, and its inverse assembles the subobjects into diagrams $S(F)\to E(F)$ in $\Fun(T_b,\Catn{n})$, functorially in $F\in\mathcal X_b$.

Let $\cS_\bullet\hookrightarrow\Fun([1],\Fun(T_\bullet,\Catn{n}))\times_{\ev_1}\mathcal X_\bullet$ be the full simplicial subcategory whose degree-$b$ entry $\cS_b$ is spanned by $(S(F)\to E(F),F)$ for $F\in\mathcal X_b$.
It is preserved by $T_\theta^*$ by~\lk{section*.843}{\textup{{\textup  {(2)}}\null }}.
The projection $\cS_b\to\mathcal X_b$ is essentially surjective, and it is fully faithful since the lifts through the pointwise monomorphisms $S(F')\to E(F')$ exist and are unique.
Hence $\cS_\bullet\xrightarrow{\simeq}\mathcal X_\bullet$ is an equivalence in $\Fun(\Delta^{\op},\CatInf)$; composing its inverse with the projection to $\Fun([1],\Fun(T_\bullet,\Catn{n}))$ yields $S\to E$ uniquely up to contractible choice.
\end{proof}

\begin{lemma}[Deletion of a top generator]
\label{lem:actnec-delete-top-generator}
Let $i\geq1$, let $f\colon(P,p)\to(P',p')$ be a morphism in $\Mol_i$, and let $e\in\Gen_i(P)$ and $e'\in\Gen_i(P')$ satisfy $f(e)\simeq e'$.
Then $P'^{-\{e'\}}\inertto P'$ (\lk{construction.7.1.7}{Construction\nobreakspace 7.1.7\null }) is an inert monomorphism, and $P^{-\{e\}}\inertto P\xrightarrow{f}P'$ factors through it, uniquely up to contractible choice.
\end{lemma}
\begin{proof}[prf:actnec-delete-top-generator]
The space $\Gen_i(P')$ is finite and discrete (\lk{lemma.3.4.3}{Lemma\nobreakspace 3.4.3\null }), so $P'^{-\{e'\}}\inertto P'$ is an inert monomorphism (\lk{lemma.8.2.13}{Lemma\nobreakspace 8.2.13\null }).
This gives uniqueness.

\emph{Step~1: $f$ sends every top generator $g\neq e$ of $P$ into $P'^{-\{e'\}}$.}
Both $P$ and $P'$ are top-cell attachments to their lower truncations (\lk{definition.2.1.2}{Definition\nobreakspace 2.1.2\null }, \lk{corollary.2.4.1}{Corollary\nobreakspace 2.4.1\null }).
Let $\deg_{e'}$ be the weighted degree of the indicator function of $e'$ (\lk{definition.2.4.15}{Definition\nobreakspace 2.4.15\null }).
By \lk{lemma.3.4.3}{Lemma\nobreakspace 3.4.3\null } and \lk{section*.186}{Lemma\nobreakspace 2.4.16\null \nobreakspace\textup{{\textup  {(iii)}}\null }},
\[
  1=\deg_{e'}(p')=\deg_{e'}\bigl(f(p)\bigr)=\sum_{g\in\Gen_i(P)}\deg_{e'}\bigl(f(g)\bigr).
\]
The term at $e$ is $1$ (\lk{section*.184}{Lemma\nobreakspace 2.4.16\null \nobreakspace\textup{{\textup  {(i)}}\null }}), so $\deg_{e'}(f(g))=0$ for every $g\neq e$.
Factor $f(g)$ as $c_i\xactto[a]Q\xinertto[j]P'$.
Then $Q$ is free (\lk{corollary.2.6.8}{Corollary\nobreakspace 2.6.8\null }), so $(Q,a)\in\Mol_i$, and the same formula for $j$ gives
\[
  0=\deg_{e'}\bigl(j(a)\bigr)=\sum_{h\in\Gen_i(Q)}\deg_{e'}\bigl(j(h)\bigr)=\#\Gen_i(j)^{-1}(e').
\]
Hence $j$, and with it $f(g)$, factors through $P'^{-\{e'\}}$ (\lk{theorem.2.6.2}{Theorem\nobreakspace 2.6.2\null }, \lk{lemma.2.1.3}{Lemma\nobreakspace 2.1.3\null }).

\emph{Step~2: gluing.}
Since $(P'^{-\{e'\}})_{\leq i-1}\simeq P'_{\leq i-1}$ (\lk{corollary.2.4.1}{Corollary\nobreakspace 2.4.1\null }), the restriction of $f$ to $P_{\leq i-1}$ factors through $P'^{-\{e'\}}$.
On each attaching boundary this factorization agrees with that of Step~1, since $P'^{-\{e'\}}\to P'$ is a monomorphism (\lk{definition.1.1.4}{Definition\nobreakspace 1.1.4\null }).
The factorizations therefore glue to a functor $P^{-\{e\}}\to P'^{-\{e'\}}$ (\lk{definition.2.1.1}{Definition\nobreakspace 2.1.1\null }).
\end{proof}

\begin{construction}[Punctured subdiagrams]
\label{con:actnec-punctured-subdiagram}
Let $i\geq1$, $b\geq0$ and $F\in\Nest_{i,b}$.
For $0\leq r\leq s\leq b$, let $e_{r,s}\in\Gen_i(F(r,s))$ be the image of the unique top generator of the $i$-atom $F(r,r)$ under $F(r,r)\inertto F(r,s)$ (\lk{section*.668}{Definition\nobreakspace 7.1.26\null \nobreakspace\textup{{\textup  {(3)}}\null }}).
Set
\[
  F_{\mathrm{ext}}^-(-1,s)=F(-1,s)\quad(0\leq s\leq b),
  \qquad
  F_{\mathrm{ext}}^-(r,s)=F(r,s)^-:=F(r,s)^{-\{e_{r,s}\}}\quad(0\leq r\leq s\leq b)
\]
(\lk{construction.7.1.7}{Construction\nobreakspace 7.1.7\null }).
The inclusions $F_{\mathrm{ext}}^-(r,s)\inertto F(r,s)$ assemble into a simplicial subdiagram $F_{\mathrm{ext}}^-\inertto F$ (\lk{lemma.8.2.17}{Lemma\nobreakspace 8.2.17\null }), the \emph{punctured subdiagram} of $F$.
\end{construction}

\begin{lemma}[Punctured subdiagrams are simplicial and preserve pushouts]
\label{lem:actnec-punctured-subdiagram}
Let $i\geq1$.
\begin{enumerate}[label=\textup{(\roman*)}]
  \item\ilb{item:actnec-punctured-subdiagram-pushouts}
  Let $F\in\Nest_{i,b}$ and $-1\leq r\leq l\leq s\leq b$ with $l\geq0$, and put $B_l=F(l,l)_{\leq i-1}$.
  Then $F_{\mathrm{ext}}^-(l,l)\simeq B_l$, and there are pushouts along inert maps out of $B_l$
  \begin{equations*}[rL]
    F(r,s)&\simeq F(r,l)\mathop{\amalg}_{B_l}F_{\mathrm{ext}}^-(l,s),\\
    F_{\mathrm{ext}}^-(r,s)&\simeq F_{\mathrm{ext}}^-(r,l)\mathop{\amalg}_{B_l}F_{\mathrm{ext}}^-(l,s),
  \end{equations*}
  where the second lies over the first and all maps are restrictions of arrows of $F$.
  \item\ilb{item:actnec-punctured-subdiagram-assembly}
  The inclusions $F_{\mathrm{ext}}^-(r,s)\to F(r,s)$ are inert monomorphisms and assemble into a simplicial functor
  \[
    \Nest_{i,\bullet}\longrightarrow\Fun\bigl([1],\Fun(T_\bullet,\Catn{i})\bigr),
    \qquad
    F\longmapsto(F_{\mathrm{ext}}^-\inertto F),
  \]
  unique up to contractible choice.
\end{enumerate}
\end{lemma}
\begin{proof}[prf:actnec-punctured-subdiagram]
\emph{Assertion~\lk{section*.846}{\textup{{\textup  {(i)}}\null }}.}
The equivalence $F_{\mathrm{ext}}^-(l,l)\simeq B_l$ is \lk{corollary.2.4.1}{Corollary\nobreakspace 2.4.1\null }.
By \lk{definition.7.1.26}{Definition\nobreakspace 7.1.26\null }, $F(l,s)\leftarrow F(l,l)\to F(r,l)$ is a substitution span with pushout $F(r,s)$, so \lk{proposition.7.1.8}{Proposition\nobreakspace 7.1.8\null } gives the first pushout, which is a pushout of computads.
For $r=-1$ the second is the first.
Let $r\geq0$.
Since $\Gen_i(B_l)=\varnothing$, the inert map $B_l\to F(r,l)$ factors through an inert map $B_l\to F_{\mathrm{ext}}^-(r,l)$.
The arrow $F(r,r)\to F(r,s)$ factors through $F(r,l)$, so $e_{r,s}$ is the image of $e_{r,l}$.
By \lk{corollary.7.1.9}{Corollary\nobreakspace 7.1.9\null } and \lk{lemma.2.1.7}{Lemma\nobreakspace 2.1.7\null }, deleting $e_{r,l}$ from the summand $F(r,l)$ deletes $e_{r,s}$ from the pushout and changes no other generator.
This is the second pushout.

\emph{Assertion~\lk{section*.847}{\textup{{\textup  {(ii)}}\null }}.}
The inclusions are inert monomorphisms by \lk{lemma.8.2.15}{Lemma\nobreakspace 8.2.15\null }.
We verify the two hypotheses of \lk{lemma.8.2.14}{Lemma\nobreakspace 8.2.14\null } for the forgetful functor $\Nest_{i,\bullet}\to\Fun(T_\bullet,\Catn{i})$ (\lk{lemma.8.2.4}{Lemma\nobreakspace 8.2.4\null }).
\begin{enumerate}[label=\textup{(\alph*)}]
  \item \emph{Arrows of $T_b$.}
  An arrow $(u,v)\to(r,s)$ with $r=-1$ needs no check, since $F_{\mathrm{ext}}^-(-1,s)=F(-1,s)$.
  For $r\geq0$ it factors as $(u,v)\to(u,s)\to(r,s)$.
  By~\lk{section*.846}{\textup{{\textup  {(i)}}\null }} for the indices $(u,v,s)$ and $(r,u,s)$, both factors preserve the subobjects.
  \item \emph{Morphisms of $\Nest_{i,b}$.}
  A morphism $F\to F'$ preserves the top generators of the diagonal atoms.
  By naturality at $(r,r)\to(r,s)$ and at $(s,s)\to(r,s)$, its component $F(r,s)\to F'(r,s)$ with $r\geq0$ sends $e_{r,s}$ to $e'_{r,s}$ and preserves the molecule marks.
  Apply \lk{lemma.8.2.15}{Lemma\nobreakspace 8.2.15\null }.
  \item \emph{Simplicial operators.}
  For $\theta\colon[a]\to[b]$, the functor $T_\theta$ fixes the index $-1$ and sends $(r,r)\to(r,s)$ to $(\theta r,\theta r)\to(\theta r,\theta s)$ for $r\geq0$ (\lk{definition.7.1.25}{Definition\nobreakspace 7.1.25\null }).
  Hence $F_{\mathrm{ext}}^-\circ T_\theta$ and $(\theta^*F)_{\mathrm{ext}}^-$ are the same subobject of $\theta^*F$.
\end{enumerate}
\end{proof}

\begin{construction}[Reduced lax Gray cylinders]
\label{con:actnec-reduced-gray-cylinder}
Write $\otimes$ for Campion's Gray tensor (\lk{proposition.A.8.7}{Proposition\nobreakspace A.8.7\null }).
For $i\geq1$ and $m\geq0$, define the \emph{reduced lax Gray cylinder} functor $\overline{\Cyl}_i^{(m)}\colon\Catn{i}\to\Catn{i+1}$ as the pushout
\[
  \overline{\Cyl}_i^{(m)}(X)=\bigl([m]\otimes X\bigr)\mathop{\amalg}_{[m]\otimes X_{\leq0}}X_{\leq0}
\]
collapsing $[m]\otimes X_{\leq0}\to[0]\otimes X_{\leq0}\simeq X_{\leq0}$ along the counit $X_{\leq0}\to X$ (\lk{section*.54}{Proposition\nobreakspace 1.1.24\null \nobreakspace\textup{{\textup  {(i)}}\null }}, \lk{lemma.4.3.20}{Lemma\nobreakspace 4.3.20\null }).
We write $\overline{\Cyl}_i$ for $\overline{\Cyl}_i^{(1)}$.
\end{construction}

\begin{construction}[Structure maps of reduced lax Gray cylinders]
\label{con:actnec-reduced-cylinder-structure-maps}
Let $i\geq1$ and $m\geq0$, and write $\iota\colon\Catn{i}\hookrightarrow\Catn{i+1}$ for the dimension inclusion (\lk{section*.54}{Proposition\nobreakspace 1.1.24\null \nobreakspace\textup{{\textup  {(i)}}\null }}), noting $\overline{\Cyl}_i^{(0)}\simeq\iota$.
Functoriality of $\overline{\Cyl}_i^{(-)}$ (\lk{construction.8.2.18}{Construction\nobreakspace 8.2.18\null }) in the ordinal variable in $\Delta$ defines the following natural transformations on $\Catn{i}$:
\begin{enumerate}[label=\textup{(\arabic*)}]
  \item\ilb{item:actnec-reduced-cylinder-structure-maps-end}
  for $0\leq r\leq m$, the \emph{endpoint inclusion} $\overline{\operatorname{end}}_m^{(r)}\colon\iota\Rightarrow\overline{\Cyl}_i^{(m)}$ (abbreviated $\overline{\operatorname{end}}^{(r)}$) induced by $r\colon[0]\to[m]$;
  \item\ilb{item:actnec-reduced-cylinder-structure-maps-half}
  the \emph{half-cylinder inclusions} $\overline{\operatorname{half}}_1,\overline{\operatorname{half}}_2\colon\overline{\Cyl}_i\Rightarrow\overline{\Cyl}_i^{(2)}$ induced by $d^2,d^0\colon[1]\to[2]$;
  \item\ilb{item:actnec-reduced-cylinder-structure-maps-crush}
  the \emph{crushing retraction} $\overline{\pi}_{\mathrm{cyl}}\colon\overline{\Cyl}_i^{(m)}\Rightarrow\iota$ induced by $[m]\to[0]$ (satisfying $\overline{\pi}_{\mathrm{cyl}}\circ\overline{\operatorname{end}}_m^{(r)}\simeq\id_\iota$);
  \item\ilb{item:actnec-reduced-cylinder-structure-maps-mid}
  for $m\geq1$, the map $\overline{\Cyl}_i(\alpha_m)\colon\overline{\Cyl}_i\Rightarrow\overline{\Cyl}_i^{(m)}$ induced by the unique active map $\alpha_m\colon[1]\actto[m]$; at $m=2$ ($\alpha_2=d^1$), we write $\overline{\operatorname{mid}}_i=\overline{\Cyl}_i(d^1)\colon\overline{\Cyl}_i\Rightarrow\overline{\Cyl}_i^{(2)}$ for the \emph{middle-face map} (satisfying $\overline{\pi}_{\mathrm{cyl}}\circ\overline{\operatorname{mid}}_i\simeq\overline{\pi}_{\mathrm{cyl}}$).
\end{enumerate}
\end{construction}

\begin{notation}[Iterated whiskers]
\label{not:actnec-iterated-whiskers}
Let $1\leq a\leq k\leq m$, let $U\in\Mol_m$, and let $X=(X_{d,\epsilon})$ be a family of molecules $X_{d,\epsilon}\in\Mol_{d+1}$ for $a\leq d<k$ and $\epsilon\in\{-,+\}$.
Suppress identity extensions.
Set $\mathcal L_{a,a}(U;X)=\mathcal R_{a,a}(U;X)=U$ and, for $a\leq d<k$,
\[
  \mathcal L_{a,d+1}(U;X)=X_{d,+}\circ_d\mathcal L_{a,d}(U;X),
  \qquad
  \mathcal R_{a,d+1}(U;X)=\mathcal R_{a,d}(U;X)\circ_dX_{d,-},
\]
whenever the $d$-faces match (\lk{definition.3.2.4}{Definition\nobreakspace 3.2.4\null }).
\end{notation}

\begin{definition}[Lax cylinder systems]
\label{def:actnec-lax-cylinder-systems}
Let $i\geq1$ and $S,T\in\Mol_i$.
A \emph{lax cylinder system} $(Z;\{Z_{r,\epsilon}\}_{1\leq r<i})$ from $S$ to $T$ in $\Mol_{i+1}$ consists of $Z\in\Mol_{i+1}$ and lax cylinder systems $Z_{r,\epsilon}\in\Mol_{r+1}$ from $S_{r,\epsilon}=\partial_r^\epsilon S$ to $T_{r,\epsilon}=\partial_r^\epsilon T$ ($1\leq r<i$, $\epsilon\in\{-,+\}$; empty for $i=1$), equipped with coherent equivalences
\[
  (Z_{r,\epsilon})_{s,\delta}\;\simeq\;Z_{s,\delta}
  \qquad(1\leq s<r<i,\;\epsilon,\delta\in\{-,+\})
\]
over the globular face identifications $\partial_s^\delta\partial_r^\epsilon S\simeq\partial_s^\delta S$ and $\partial_s^\delta\partial_r^\epsilon T\simeq\partial_s^\delta T$, compatible with all further face restrictions, together with boundary equivalences (suppressing the identity extensions $J_j^i$ of the lower-dimensional molecules)
\begin{equations*}[rL]
  \partial_i^-Z&\simeq\mathcal L_{1,i}(S;Z)=Z_{i-1,+}\circ_{i-1}\bigl(\cdots\circ_2(Z_{1,+}\circ_1 S)\cdots\bigr),\\
  \partial_i^+Z&\simeq\mathcal R_{1,i}(T;Z)=\bigl((T\circ_1 Z_{1,-})\circ_2\cdots\bigr)\circ_{i-1}Z_{i-1,-}
\end{equations*}
(\lk{notation.8.2.20}{Notation\nobreakspace 8.2.20\null }), compatible with those lower-face identifications.
For $S,M,T\in\Mol_i$, two lax cylinder systems $(Z^{(1)};\{Z^{(1)}_{r,\epsilon}\})$ from $S$ to $M$ and $(Z^{(2)};\{Z^{(2)}_{r,\epsilon}\})$ from $M$ to $T$ in $\Mol_{i+1}$ are \emph{composable} when equipped with a coherent identification of the common boundary diagram on $M$ and its faces $M_{r,\epsilon}=\partial_r^\epsilon M$.
\end{definition}

\begin{lemma}[Whisker interchange]
\label{lem:actnec-whisker-interchange}
Let $0\leq r<d<n$, and let $X,Y\in\Mol_n$ be composable in direction $d$ with common $d$-face $V$.
Let $A\in\Mol_{r+1}$, and suppress its identity extensions.
\begin{enumerate}[label=\textup{(\roman*)}]
  \item\ilb{item:actnec-whisker-interchange-left}
  If $\partial_r^+V\simeq\partial_r^-A$, then $A\circ_r(Y\circ_dX)\simeq(A\circ_rY)\circ_d(A\circ_rX)$.
  \item\ilb{item:actnec-whisker-interchange-right}
  If $\partial_r^-V\simeq\partial_r^+A$, then $(Y\circ_dX)\circ_rA\simeq(Y\circ_rA)\circ_d(X\circ_rA)$.
  \item\ilb{item:actnec-whisker-interchange-associativity}
  For every $0\leq q<n$, composition $\circ_q$ in $\Mol_n$ is associative.
\end{enumerate}
These equivalences are natural in the molecules with their gluings and compatible with all further face restrictions.
\end{lemma}
\begin{proof}[prf:actnec-whisker-interchange]
For~\lk{section*.853}{\textup{{\textup  {(i)}}\null }}, let $G=(c_n\amalg_{c_d}c_n)\amalg_{c_r}c_{r+1}$, with $c_{r+1}$ attached at the $r$-target.
The globular sum $G$ is a pushout of free categories (\lk{lemma.5.3.18}{Lemma\nobreakspace 5.3.18\null }, \lk{section*.277}{Theorem\nobreakspace 3.2.3\null \nobreakspace\textup{{\textup  {(iii)}}\null }}).
By \lk{section*.275}{Theorem\nobreakspace 3.2.3\null \nobreakspace\textup{{\textup  {(i)}}\null }}, $X$, $Y$ and $A$ with their gluings determine one molecule $\Gamma\in\Mol(G)$.
By \lk{definition.3.2.4}{Definition\nobreakspace 3.2.4\null }, each side of~\lk{section*.853}{\textup{{\textup  {(i)}}\null }} is the restriction of $\Gamma$ along a functor $c_n\to G$.
The two functors are cells of a strict $n$-category (\lk{section*.50}{Proposition\nobreakspace 1.1.21\null \nobreakspace\textup{{\textup  {(i)}}\null }}).
They agree by strict interchange, because the identity $n$-cell $1_A$ of the last generator satisfies $1_A\circ_d1_A=1_A$.
Faces and composites are restrictions, so the functoriality of restriction (\lk{definition.3.1.4}{Definition\nobreakspace 3.1.4\null }) gives the naturality and the compatibility with faces.

For~\lk{section*.854}{\textup{{\textup  {(ii)}}\null }} use $c_{r+1}\amalg_{c_r}(c_n\amalg_{c_d}c_n)$, and for~\lk{section*.855}{\textup{{\textup  {(iii)}}\null }} use $c_n\amalg_{c_q}c_n\amalg_{c_q}c_n$ and strict associativity.
\end{proof}

\begin{lemma}[Lax vertical composites are well defined]
\label{lem:actnec-lax-vertical-composite}
Let $i\geq1$, and let $(Z^{(1)};\{Z^{(1)}_{r,\epsilon}\}_{1\leq r<i})$ ($S\to M$) and $(Z^{(2)};\{Z^{(2)}_{r,\epsilon}\}_{1\leq r<i})$ ($M\to T$) be composable lax cylinder systems in $\Mol_{i+1}$ (\lk{definition.8.2.21}{Definition\nobreakspace 8.2.21\null }).
Define whiskers inductively by $\cW_1^{\mathrm{lo}}=\id$, $\cW_1^{\mathrm{hi}}=\id$, and for $2\leq r\leq i$,
\begin{equations*}[rL]
  \cW_r^{\mathrm{lo}}(X)&=\cW_{r-1}^{\mathrm{hi}}(Z^{(2)}_{r-1,+})\circ_{r-1}\cW_{r-1}^{\mathrm{lo}}(X),\\
  \cW_r^{\mathrm{hi}}(Y)&=\cW_{r-1}^{\mathrm{hi}}(Y)\circ_{r-1}\cW_{r-1}^{\mathrm{lo}}(Z^{(1)}_{r-1,-}).
\end{equations*}
Then every composition $\circ_{r-1}$ in $\cW_r^{\mathrm{lo}}(Z^{(1)})$ and $\cW_r^{\mathrm{hi}}(Z^{(2)})$ ($2\leq r\leq i$) is well defined, we have $\partial_i^+\cW_i^{\mathrm{lo}}(Z^{(1)})\simeq\partial_i^-\cW_i^{\mathrm{hi}}(Z^{(2)})$, and the composite
\[
  Z^{(2)}\circ_{\mathrm{lax}}Z^{(1)}=\cW_i^{\mathrm{hi}}(Z^{(2)})\circ_i\cW_i^{\mathrm{lo}}(Z^{(1)})
\]
together with $\{Z^{(2)}_{r,\epsilon}\circ_{\mathrm{lax}}Z^{(1)}_{r,\epsilon}\}_{1\leq r<i}$ forms a lax cylinder system from $S$ to $T$ in $\Mol_{i+1}$.
\end{lemma}
\begin{proof}[prf:actnec-lax-vertical-composite]
Suppress identity extensions.
Every gluing below is along faces of the common diagram on $M$ of \lk{definition.8.2.21}{Definition\nobreakspace 8.2.21\null }, with the identifications given there.
Composition and restriction to faces are functorial on diagrams of molecules (\lk{section*.277}{Theorem\nobreakspace 3.2.3\null \nobreakspace\textup{{\textup  {(iii)}}\null }}, \lk{lemma.3.1.8}{Lemma\nobreakspace 3.1.8\null }), so all identifications below are compatible with further face restrictions.

\emph{Notation.}
Let $a$ be either $*$, of height $k=i$, or a pair $(k,\epsilon)$, of height $1\leq k<i$.
Write $F^*=Z^{(1)}$, $G^*=Z^{(2)}$, $F^{k,\epsilon}=Z^{(1)}_{k,\epsilon}$ and $G^{k,\epsilon}=Z^{(2)}_{k,\epsilon}$, where $F^a$ goes from $S^a$ to $M^a$ and $G^a$ from $M^a$ to $T^a$.
For $1\leq r\leq i$ and $a$ of height $k\geq r$, set
\begin{equations*}[rL1rL]
  L_r^a&=\cW_r^{\mathrm{lo}}(F^a),&
  H_r^a&=\cW_r^{\mathrm{hi}}(G^a),\\
  D_r^a&=\mathcal L_{1,r}(S^a;C),&
  E_r^a&=\mathcal R_{1,r}(T^a;C),\\
  B_1^a&=M^a,&
  B_{r+1}^a&=H_r^{r,+}\circ_rB_r^a\circ_rL_r^{r,-}\quad(r<k),
\end{equations*}
where $C$ is the family of the lax composites $C^{d,\delta}=G^{d,\delta}\circ_{\mathrm{lax}}F^{d,\delta}$.

\emph{Claim.}
We prove by induction on $1\leq r\leq i$ that these molecules are defined for every $a$ of height $k\geq r$ and satisfy:
\begin{enumerate}[label=\textup{(\arabic*)}]
  \item $\partial_t^\delta U_r^a\simeq U_r^{t,\delta}$ for $U\in\{D,B,E\}$, $r\leq t<k$ and $\delta\in\{-,+\}$;
  \item the boundary equations
  \begin{equations*}[rL1rL]
    \partial_k^-L_r^a&\simeq\mathcal L_{r,k}(D_r^a;L_r),&
    \partial_k^+L_r^a&\simeq\mathcal R_{r,k}(B_r^a;L_r),\\
    \partial_k^-H_r^a&\simeq\mathcal L_{r,k}(B_r^a;H_r),&
    \partial_k^+H_r^a&\simeq\mathcal R_{r,k}(E_r^a;H_r).
  \end{equations*}
\end{enumerate}
For $r=1$, (1) is globularity, and (2) holds by \lk{definition.8.2.21}{Definition\nobreakspace 8.2.21\null }.

\emph{The lax composites of height $r$.}
Assume the claim for $r$, and let $a$ have height $r$.
By~(2), the $r$-faces of $L_r^a$ are $D_r^a$ and $B_r^a$, and those of $H_r^a$ are $B_r^a$ and $E_r^a$.
Hence $C^a=H_r^a\circ_rL_r^a$ is defined and has $r$-faces $D_r^a=\mathcal L_{1,r}(S^a;C)$ and $E_r^a=\mathcal R_{1,r}(T^a;C)$ (\lk{section*.313}{Lemma\nobreakspace 3.4.1\null \nobreakspace\textup{{\textup  {(iii)}}\null }\nobreakspace\textup{{\textup  {(b)}}\null }}).
Together with the systems $C^{d,\delta}$ for $d<r$ it is a lax cylinder system from $S^a$ to $T^a$.
For $r=i$ and $a=*$ this is the assertion of the lemma.

\emph{Inductive step $r\to r+1$ for $1\leq r<i$.}
Let $a$ have height $k>r$.
By~(1), (2), globularity and \lk{section*.313}{Lemma\nobreakspace 3.4.1\null \nobreakspace\textup{{\textup  {(iii)}}\null }\nobreakspace\textup{{\textup  {(b)}}\null }},
\[
  \partial_r^-L_r^a\simeq D_r^{r,-},
  \qquad
  \partial_r^+L_r^a\simeq B_r^{r,+},
  \qquad
  \partial_r^-H_r^a\simeq B_r^{r,-},
  \qquad
  \partial_r^+H_r^a\simeq E_r^{r,+}.
\]
By~(2) at height $r$, the same identifications result from the other $k$-face in each case.
Put $P=H_r^{r,+}$ and $Q=L_r^{r,-}$.
By~(2) at height $r$, $\partial_r^-P\simeq B_r^{r,+}$ and $\partial_r^+Q\simeq B_r^{r,-}$, so
\begin{equations*}[rL1rL]
  L_{r+1}^a&=P\circ_rL_r^a,&
  H_{r+1}^a&=H_r^a\circ_rQ,\\
  D_{r+1}^a&=C^{r,+}\circ_rD_r^a,&
  E_{r+1}^a&=E_r^a\circ_rC^{r,-},
\end{equations*}
and $B_{r+1}^a=P\circ_rB_r^a\circ_rQ$ are defined.

The molecules $P$, $Q$ and $C^{r,\pm}$ have dimension $r+1$.
For $r<t\leq k$ they are therefore unchanged by $\partial_t^\delta$ (\lk{section*.309}{Lemma\nobreakspace 3.4.1\null \nobreakspace\textup{{\textup  {(i)}}\null }}), and $\partial_t^\delta$ commutes with $\circ_r$ (\lk{section*.312}{Lemma\nobreakspace 3.4.1\null \nobreakspace\textup{{\textup  {(iii)}}\null }\nobreakspace\textup{{\textup  {(a)}}\null }}).
For $t<k$ this gives~(1) for $r+1$.
For $t=k$ it gives
\[
  \partial_k^\delta L_{r+1}^a\simeq P\circ_r\partial_k^\delta L_r^a,
  \qquad
  \partial_k^\delta H_{r+1}^a\simeq\partial_k^\delta H_r^a\circ_rQ.
\]
By \lk{section*.853}{Lemma\nobreakspace 8.2.22\null \nobreakspace\textup{{\textup  {(i)}}\null }} and \lk{section*.854}{Lemma\nobreakspace 8.2.22\null \nobreakspace\textup{{\textup  {(ii)}}\null }}, $P\circ_r(-)$ and $(-)\circ_rQ$ distribute over the compositions $\circ_d$ with $r<d<k$ in~(2).
They replace $L_r^{d,\delta}$ by $L_{r+1}^{d,\delta}$ and $H_r^{d,\delta}$ by $H_{r+1}^{d,\delta}$.
At $d=r$, associativity (\lk{section*.855}{Lemma\nobreakspace 8.2.22\null \nobreakspace\textup{{\textup  {(iii)}}\null }}) gives
\begin{equations*}[rL]
  P\circ_r(L_r^{r,+}\circ_rD_r^a)&\simeq C^{r,+}\circ_rD_r^a=D_{r+1}^a,\\
  P\circ_r(B_r^a\circ_rL_r^{r,-})&\simeq B_{r+1}^a\simeq(H_r^{r,+}\circ_rB_r^a)\circ_rQ,\\
  (E_r^a\circ_rH_r^{r,-})\circ_rQ&\simeq E_r^a\circ_rC^{r,-}=E_{r+1}^a.
\end{equations*}
These are the equations~(2) for $r+1$.
\end{proof}

\begin{definition}[Lax vertical composition]
\label{def:actnec-lax-vertical-composition}
For composable lax cylinder systems $Z^{(1)}$ ($S\to M$) and $Z^{(2)}$ ($M\to T$) in $\Mol_{i+1}$, the whiskers and composite of \lk{lemma.8.2.23}{Lemma\nobreakspace 8.2.23\null } are denoted $\cW_r^{\mathrm{lo}}$, $\cW_r^{\mathrm{hi}}$ ($1\leq r\leq i$) and $Z^{(2)}\circ_{\mathrm{lax}}Z^{(1)}$ (the \emph{lax vertical composite}).
\end{definition}

\begin{lemma}[Generators of reduced lax Gray cylinders]
\label{lem:actnec-reduced-cylinder-generators}
Let $i\geq1$, $m\geq0$, and let $\overline{\Cyl}_i^{(m)}\colon\Catn{i}\to\Catn{i+1}$ be the reduced lax Gray cylinder (\lk{construction.8.2.18}{Construction\nobreakspace 8.2.18\null }).
Then:
\begin{enumerate}[label=\textup{(\roman*)}]
  \item\ilb{item:actnec-reduced-cylinder-generators-computads}
  $\overline{\Cyl}_i^{(m)}$ restricts to $\Free_i\to\Free_{i+1}$, preserves inert maps, and lifts to a colimit-preserving functor $\overline{\Cyl}_i^{(m)}\colon\Cpd_i\to\Cpd_{i+1}$ with
  \begin{equations*}[rL]
    \Gen_0\bigl(\overline{\Cyl}_i^{(m)}K\bigr)&\simeq\Gen_0(K),\\
    \Gen_1\bigl(\overline{\Cyl}_i^{(m)}K\bigr)&\simeq\Gen_1(K)\times\{0,\ldots,m\},\\
    \Gen_d\bigl(\overline{\Cyl}_i^{(m)}K\bigr)&\simeq\bigl(\Gen_d(K)\times\{0,\ldots,m\}\bigr)\amalg\bigl(\Gen_{d-1}(K)\times\{1,\ldots,m\}\bigr)
    \quad(2\leq d\leq i),\\
    \Gen_{i+1}\bigl(\overline{\Cyl}_i^{(m)}K\bigr)&\simeq\Gen_i(K)\times\{1,\ldots,m\}.
  \end{equations*}
  \item\ilb{item:actnec-reduced-cylinder-generators-truncation}
  For $i\geq2$ and $X\in\Free_i$, there is a natural equivalence $(\overline{\Cyl}_i^{(m)}X)_{\leq i-1}\simeq(\overline{\Cyl}_i^{(m)}(X_{\leq i-1}))_{\leq i-1}$.
  \item\ilb{item:actnec-reduced-cylinder-generators-gluing}
  For all $a,b\geq0$ and $X\in\Catn{i}$, gluing along $\overline{\operatorname{end}}_a^{(a)}$ and $\overline{\operatorname{end}}_b^{(0)}$ (\lk{construction.8.2.19}{Construction\nobreakspace 8.2.19\null }) yields a natural equivalence
  \[
    \overline{\Cyl}_i^{(a+b)}(X)\;\simeq\;\overline{\Cyl}_i^{(a)}(X)\mathop{\amalg}_{\iota X}\overline{\Cyl}_i^{(b)}(X).
  \]
\end{enumerate}
\end{lemma}
\begin{proof}[prf:actnec-reduced-cylinder-generators]
\emph{Assertion~\lk{section*.858}{\textup{{\textup  {(i)}}\null }}.}
The ordinal $[m]$ is free on its vertices and adjacent arrows (\lk{section*.51}{Proposition\nobreakspace 1.1.21\null \nobreakspace\textup{{\textup  {(ii)}}\null }}, \lk{theorem.2.6.2}{Theorem\nobreakspace 2.6.2\null }, \lk{lemma.2.1.7}{Lemma\nobreakspace 2.1.7\null }).
Applied to the globe attaching squares of \lk{lemma.4.3.19}{Lemma\nobreakspace 4.3.19\null }, the free and inert clauses of \lk{theorem.4.3.33}{Theorem\nobreakspace 4.3.33\null } give the generator formula for $[m]\otimes\Free K$.
In degree $d$ the two summands are the $m+1$ copies of $\Gen_d(K)$ over the vertices and the $m$ copies of $\Gen_{d-1}(K)$ over the arrows, where a summand is empty if its generator index lies outside $[0,i]$.
The counit $(\Free K)_{\leq0}\to\Free K$ is the inclusion of the zero-skeleton computad by \lk{corollary.2.4.1}{Corollary\nobreakspace 2.4.1\null }.
Its left interval tensor is inert and contains exactly the degree-zero generators and the degree-one summand over the ordinal arrows.
By \lk{proposition.2.8.4}{Proposition\nobreakspace 2.8.4\null }, crushing the interval on those generators adjoins the complementary generators to $(\Free K)_{\leq0}$.
These are the displayed generators of the reduced cylinder.

A map of computads $K\to L$ sends each of the two tensor summands into its corresponding summand, by naturality of the unreduced formula.
It preserves the subcomputads tensored from the zero skeleta and the complementary generator data.
The relative attachment construction over the zero skeleta thus gives a map of the reduced computads at each skeletal degree (\lk{proposition.2.8.4}{Proposition\nobreakspace 2.8.4\null }).
This proves inert preservation by \lk{theorem.2.6.2}{Theorem\nobreakspace 2.6.2\null }.
The functors on $\Cpd_i$ obtained by taking the zero skeleton and by taking the free category preserve small colimits (\lk{corollary.2.4.1}{Corollary\nobreakspace 2.4.1\null }, \lk{lemma.2.1.7}{Lemma\nobreakspace 2.1.7\null }, \lk{proposition.2.7.2}{Proposition\nobreakspace 2.7.2\null }).
Consequently the pushout defining the reduced cylinder preserves these colimits by separate colimit preservation of the tensor and interchange of colimits.
The free realization preserves computad colimits (\lk{lemma.2.1.7}{Lemma\nobreakspace 2.1.7\null }) and detects equivalences (\lk{lemma.2.6.1}{Lemma\nobreakspace 2.6.1\null }), so the induced computad functor preserves them.

\emph{Assertion~\lk{section*.859}{\textup{{\textup  {(ii)}}\null }}.}
The inclusion of the reduced cylinder on $X_{\leq i-1}$ into that on $X$ is the computad map obtained by applying the preceding construction to the skeletal inclusion.
It is an equivalence on each generator space in degrees at most $i-1$ by the same natural generator formula.
The truncated map is an equivalence by \lk{corollary.2.4.1}{Corollary\nobreakspace 2.4.1\null } and \lk{lemma.2.6.1}{Lemma\nobreakspace 2.6.1\null }.

\emph{Assertion~\lk{section*.860}{\textup{{\textup  {(iii)}}\null }}.}
The adjoining intervals give $[a+b]\simeq[a]\amalg_{[0]}[b]$ (\lk{section*.51}{Proposition\nobreakspace 1.1.21\null \nobreakspace\textup{{\textup  {(ii)}}\null }}).
Tensoring with $X$ and with $X_{\leq0}$ preserves this pushout (\lk{lemma.4.3.20}{Lemma\nobreakspace 4.3.20\null }).
Interchanging it with the crushing pushouts gives the required equivalence.
\end{proof}

\begin{proposition}[Reduced lax Gray cylinders of molecules are molecules]
\label{prop:actnec-reduced-cylinder-molecules}
Let $i\geq1$ and $m\geq0$, with $\overline{\Cyl}_i^{(m)}$ and its structure maps as in \lk{construction.8.2.18}{Construction\nobreakspace 8.2.18\null }--\lk{construction.8.2.19}{Construction\nobreakspace 8.2.19\null }.
Then:
\begin{enumerate}[label=\textup{(\roman*)}]
  \item\ilb{item:actnec-reduced-cylinder-molecules-active}
  $\overline{\Cyl}_i^{(m)}$ preserves active morphisms in $\Catn{i}$ and restricts to $\Mol_i\to\Mol_{i+1}$ (with $\overline{\Cyl}_i^{(0)}=\walkingid^*$).
  \item\ilb{item:actnec-reduced-cylinder-molecules-atoms}
  For $m=1$, $\overline{\Cyl}_i$ sends every $i$-atom $A=\At(B)$ ($B=A_{<i}$) to an $(i+1)$-atom with boundary profile $\overline{\Cyl}_i(B)\amalg_{B^{(0)}\amalg B^{(1)}}(A^{(0)}\amalg A^{(1)})$.
  \item\ilb{item:actnec-reduced-cylinder-molecules-maps}
  On $\Free_i$, $\overline{\operatorname{end}}_m^{(r)}$ ($0\leq r\leq m$) and $\overline{\operatorname{half}}_1,\overline{\operatorname{half}}_2$ are objectwise inert, while $\overline{\pi}_{\mathrm{cyl}}$ and $\overline{\Cyl}_i(\alpha_m)$ ($m\geq1$, in particular $\overline{\operatorname{mid}}_i$) are objectwise active and preserve molecule marks on $\Mol_i$.
\end{enumerate}
\end{proposition}
\begin{proof}[prf:actnec-reduced-cylinder-molecules]
\emph{Step~1: $\overline{\Cyl}_i^{(m)}$ and its active structure maps preserve active maps.}
Write $q_X^{(m)}\colon[m]\otimes X\to\overline{\Cyl}_i^{(m)}(X)$ for the crushing pushout leg.
The ordinal collapse $[m]\to[0]$ is active in $\Catn{1}$ (\lk{section*.113}{Proposition\nobreakspace 1.3.9\null \nobreakspace\textup{{\textup  {(i)}}\null }}) and remains active in $\Catn{i+1}$ (\lk{section*.97}{Lemma\nobreakspace 1.2.18\null \nobreakspace\textup{{\textup  {(i)}}\null }}).
The map $[m]\otimes X_{\leq0}\to X_{\leq0}$ is the space-indexed coproduct of $[m]\to[0]$ indexed by $X_{\leq0}$ (\lk{notation.1.1.8}{Notation\nobreakspace 1.1.8\null }, \lk{proposition.A.8.7}{Proposition\nobreakspace A.8.7\null }).
It is active, as is its cobase change $q_X^{(m)}$ (\lk{section*.90}{Corollary\nobreakspace 1.2.16\null \nobreakspace\textup{{\textup  {(i)}}\null }}).
For every active $f\colon X\actto X'$ in $\Catn{i}$, $[m]\otimes f$ is active (\lk{proposition.4.3.32}{Proposition\nobreakspace 4.3.32\null }, \lk{proposition.4.3.31}{Proposition\nobreakspace 4.3.31\null }), so $\overline{\Cyl}_i^{(m)}(f)\circ q_X^{(m)}\simeq q_{X'}^{(m)}\circ([m]\otimes f)$ is active, making $\overline{\Cyl}_i^{(m)}(f)$ active by left cancellation (\lk{section*.86}{Proposition\nobreakspace 1.2.15\null \nobreakspace\textup{{\textup  {(iv)}}\null }}).
Likewise, since $\alpha_m\colon[1]\actto[m]$ ($m\geq1$) and $[m]\actto[0]$ are active in $\Catn{1}$, \lk{proposition.4.3.32}{Proposition\nobreakspace 4.3.32\null }, \lk{proposition.4.3.31}{Proposition\nobreakspace 4.3.31\null } and left cancellation against $q_X^{(1)}$ or $q_X^{(m)}$ show that $\overline{\Cyl}_i(\alpha_m)$ and $\overline{\pi}_{\mathrm{cyl}}$ are objectwise active.
The endpoint and half-cylinder inclusions come from inert ordinal maps $[0]\to[m]$ and $[1]\to[2]$.
The relative attachment descriptions for the two ordinals are related by the induced maps of generator summands.
On the zero skeleta they give the identity of $X_{\leq0}$.
They therefore descend to maps of the reduced computads by the relative construction of \lk{section*.858}{Lemma\nobreakspace 8.2.25\null \nobreakspace\textup{{\textup  {(i)}}\null }}.
Their realizations are inert (\lk{theorem.2.6.2}{Theorem\nobreakspace 2.6.2\null }).

\emph{Step~2: $\overline{\Cyl}_i^{(m)}(D)\in\Mol_{i+1}$ and marks are preserved.}
For every $(D,p)\in\Mol_i$, the composite
\[
  p_{\overline{\Cyl}_i(D)}\colon c_{i+1}\xactto[t_{1,i}]c_1\otimes c_i\xactto[c_1\otimes p]c_1\otimes D\xactto[q_D^{(1)}]\overline{\Cyl}_i(D)
\]
is active (\lk{lemma.4.3.19}{Lemma\nobreakspace 4.3.19\null }, \lk{proposition.4.3.32}{Proposition\nobreakspace 4.3.32\null }, \lk{proposition.4.3.31}{Proposition\nobreakspace 4.3.31\null }) and $\overline{\Cyl}_i(D)\in\Free_{i+1}$ (\lk{section*.858}{Lemma\nobreakspace 8.2.25\null \nobreakspace\textup{{\textup  {(i)}}\null }}), making $\overline{\Cyl}_i(D)\in\Mol_{i+1}$ functorially in $D\in\Mol_i$.
For $m\geq1$, postcomposing $p_{\overline{\Cyl}_i(D)}$ with active $\overline{\Cyl}_i(\alpha_m)$ makes $\overline{\Cyl}_i^{(m)}(D)\in\Mol_{i+1}$ so that $\overline{\Cyl}_i(\alpha_m)$ preserves marks, while $\overline{\Cyl}_i^{(0)}(D)=\walkingid^*D\in\Mol_{i+1}$ (\lk{section*.278}{Theorem\nobreakspace 3.2.3\null \nobreakspace\textup{{\textup  {(iv)}}\null }}).
For mark preservation of $\overline{\pi}_{\mathrm{cyl}}$, the case $m=0$ is trivial ($\overline{\pi}_{\mathrm{cyl}}=\id_\iota$); for $m\geq1$, the relation $\overline{\pi}_{\mathrm{cyl}}\circ\overline{\Cyl}_i(\alpha_m)\simeq\overline{\pi}_{\mathrm{cyl}}$ reduces to $m=1$.
At $D=c_i$, \lk{lemma.1.1.32}{Lemma\nobreakspace 1.1.32\null } writes $\overline{\pi}_{\mathrm{cyl},c_i}\circ p_{\overline{\Cyl}_i(c_i)}\simeq u\circ\walkingid$ for some $u\colon c_i\to c_i$; left cancellation against $\walkingid\in\Act$ makes $u$ active (\lk{section*.86}{Proposition\nobreakspace 1.2.15\null \nobreakspace\textup{{\textup  {(iv)}}\null }}), and \lk{lemma.3.4.5}{Lemma\nobreakspace 3.4.5\null } forces $u\simeq\id_{c_i}$.
Naturality of $\overline{\pi}_{\mathrm{cyl}}$ along $p\colon c_i\actto D$ then yields $\overline{\pi}_{\mathrm{cyl},D}\circ p_{\overline{\Cyl}_i(D)}\simeq p\circ\walkingid$, proving~\lk{section*.862}{\textup{{\textup  {(i)}}\null }} and~\lk{section*.864}{\textup{{\textup  {(iii)}}\null }}.

\emph{Step~3: $\overline{\Cyl}_i$ sends atoms to atoms~\lk{section*.863}{\textup{{\textup  {(ii)}}\null }}.}
For an $i$-atom $A=\At(B)$ ($B=A_{<i}$), $c_1\otimes A\simeq\partial(c_1\otimes A)\amalg_{\partial c_{i+1}}c_{i+1}$ is an $(i+1)$-atom with active attaching sphere $\alpha\colon\partial c_{i+1}\actto\partial(c_1\otimes A)$ (\lk{theorem.4.3.33}{Theorem\nobreakspace 4.3.33\null }, \lk{lemma.4.3.19}{Lemma\nobreakspace 4.3.19\null }, \lk{proposition.4.3.32}{Proposition\nobreakspace 4.3.32\null }, \lk{proposition.4.3.31}{Proposition\nobreakspace 4.3.31\null }).
Because $i\geq1$, $B_{\leq0}\xrightarrow{\simeq}A_{\leq0}$ (\lk{corollary.2.3.24}{Corollary\nobreakspace 2.3.24\null }), so $c_1\otimes A_{\leq0}\inertto c_1\otimes A$ factors through $c_1\otimes B\inertto\partial(c_1\otimes A)$.
Crushing $c_1\otimes A_{\leq0}\actto A_{\leq0}$ inside $\partial(c_1\otimes A)$ yields an active map $q_\partial\colon\partial(c_1\otimes A)\actto\overline{\Cyl}_i^\partial(A):=\overline{\Cyl}_i(B)\amalg_{B^{(0)}\amalg B^{(1)}}(A^{(0)}\amalg A^{(1)})\in\Free_i$ (\lk{proposition.2.8.4}{Proposition\nobreakspace 2.8.4\null }).
By pushout pasting, $\overline{\Cyl}_i(A)\simeq\overline{\Cyl}_i^\partial(A)\amalg_{\partial c_{i+1}}c_{i+1}$ along the active sphere $q_\partial\circ\alpha$, so $\overline{\Cyl}_i(A)$ is an $(i+1)$-atom with boundary profile $\overline{\Cyl}_i^\partial(A)$.
\end{proof}

\begin{lemma}[The left five-term square and its crushed form]
\label{lem:gray-campion-left-crushed-suspension}
In the notation of \lk{notation.4.3.17}{Notation\nobreakspace 4.3.17\null }, there is a natural pushout
\[
  I\otimes\Sigma X\simeq W_L(X)
  \mathop{\amalg}_{\Sigma(E\otimes X)}\Sigma(I\otimes X),
  \qquad
  W_L(X)=(E\otimes\Sigma X)\mathop{\amalg}_{E\otimes E}(I\otimes E).
\]
Its map from $\Sigma(E\otimes X)$ to $W_L(X)$ sends the two suspensions at $h=0,1$ along the long homs of the wedges
\[
  (I\otimes\{+\})\circ_0(\{0\}\otimes\Sigma X),
  \qquad
  (\{1\}\otimes\Sigma X)\circ_0(I\otimes\{-\}),
\]
respectively. The cocone leg from the suspended product induces a natural equivalence
\[
  \psi_X\colon\Sigma(I\otimes X)\xrightarrow{\simeq}
    (I\otimes\Sigma X)\mathop{\amalg}_{I\otimes E} E ,
\]
where $I\otimes E\to E$ collapses $I$. On each suspended end $\Sigma(\{h\}\otimes X)$ it is the quotient of the end $\{h\}\otimes\Sigma X$ for that same $h$.
\end{lemma}
\begin{proof}[prf:gray-campion-left-crushed-suspension]
\emph{Step~1: the left square.}
Put $Y=X^{\opd{\mathrm{odd}}}$, and apply even duality to the pushout of \lk{lemma.4.3.15}{Lemma\nobreakspace 4.3.15\null } at $Y$ with the outside edges of \lk{lemma.4.3.18}{Lemma\nobreakspace 4.3.18\null }.
Even duality swaps the tensor factors and fixes the ends of $I$ and the poles of $(\Sigma Y)^{\opd{\mathrm{even}}}\simeq\Sigma X$ (\lk{lemma.4.3.14}{Lemma\nobreakspace 4.3.14\null }), so the outside term becomes $W_L(X)$ and the pushout becomes $I\otimes\Sigma X$.
Inside the suspension the duality is odd, so
\[
  \bigl(\Sigma(Y\otimes I)\bigr)^{\opd{\mathrm{even}}}\simeq\Sigma(I\otimes X),
  \qquad
  \bigl(\Sigma(Y\otimes\{k\})\bigr)^{\opd{\mathrm{even}}}\simeq\Sigma(\{1-k\}\otimes X).
\]
Even duality preserves the order of composition along objects.
Hence the whiskering at $k=1$ becomes the first long hom, at $h=0$, and the whiskering at $k=0$ becomes the second, at $h=1$.

\emph{Step~2: the crushed outside-edge term.}
Put $Q_X=W_L(X)\amalg_{I\otimes E}E$.
Pushout pasting gives
\[
  Q_X\simeq(E\otimes\Sigma X)\mathop{\amalg}_{E\otimes E}E\simeq\Sigma X\mathop{\amalg}_E\Sigma X\simeq\Sigma(E\otimes X),
\]
since $E\otimes E\to E$, $(h,\epsilon)\mapsto\epsilon$, is the fold map of $E$ (\lk{notation.1.1.26}{Notation\nobreakspace 1.1.26\null }, \lk{proposition.A.8.7}{Proposition\nobreakspace A.8.7\null }, \lk{section*.374}{Lemma\nobreakspace 4.3.7\null \nobreakspace\textup{{\textup  {(ii)}}\null }}).
Let $j_0,j_1\colon\Sigma X\to Q_X$ be the coproduct maps under $E$.
On the first wedge, the quotient map to $Q_X$ is the retraction $\Sigma X\vee I\to\Sigma X$ collapsing $I$ to $+$, followed by $j_0$.
On the second, it is the retraction $I\vee\Sigma X\to\Sigma X$ collapsing $I$ to $-$, followed by $j_1$.

Each retraction composed with its long hom is naturally the identity of $\Sigma X$ under $E$.
For $X=a\in\Theta$, the two composites act on the hom of the strict suspension by $u\mapsto1_+\circ_0u$ and $u\mapsto u\circ_01_-$ (\lk{lemma.4.3.15}{Lemma\nobreakspace 4.3.15\null }), which are identities by the strict unit laws.
The general case follows by writing $X$ as a colimit of objects of $\Theta$ (\lk{proposition.4.3.6}{Proposition\nobreakspace 4.3.6\null }), because $\Sigma$ preserves colimits under $E$ (\lk{section*.373}{Lemma\nobreakspace 4.3.7\null \nobreakspace\textup{{\textup  {(i)}}\null }}).
Hence the attaching map $\Sigma(E\otimes X)\to Q_X$ restricts to $j_0$ and $j_1$, so it is the inverse of the displayed equivalence.

\emph{Step~3: pasting.}
By Step~1 and the definition of $Q_X$,
\[
  (I\otimes\Sigma X)\mathop{\amalg}_{I\otimes E}E\simeq Q_X\mathop{\amalg}_{\Sigma(E\otimes X)}\Sigma(I\otimes X).
\]
By Step~2 the leg $\psi_X$ from $\Sigma(I\otimes X)$ is an equivalence.
Its restriction to $\Sigma(\{h\}\otimes X)$ is $j_h$ followed by the map from $Q_X$ to the pushout, which is the quotient of $\{h\}\otimes\Sigma X$.
\end{proof}

\begin{proposition}[Signed faces of Campion's left globe cylinder]
\label{prop:gray-campion-left-globe-faces}
Let $L_j=I\otimes c_j$ with its active atom mark, using \lk{notation.4.3.17}{Notation\nobreakspace 4.3.17\null }. For $j=0$, its two $0$-faces are the interval ends $0,1$. For $j\geq1$, put $C_r^\epsilon=I\otimes\partial_r^\epsilon c_j$ for $0\leq r<j$, and $S_h=\{h\}\otimes c_j$ for $h=0,1$. Suppress identity extensions of lower-dimensional factors to dimension $j$. Starting with $A_{-1}=S_0$ and $B_{-1}=S_1$, set
\[
  A_r=C_r^+\circ_r A_{r-1},\qquad
  B_r=B_{r-1}\circ_r C_r^-
  \qquad(0\leq r<j).
\]
Then $\partial_j^-L_j\simeq A_{j-1}$ and $\partial_j^+L_j\simeq B_{j-1}$, with inclusions assembled from the indicated end and face tensor maps.
\end{proposition}
\begin{proof}[prf:gray-campion-left-globe-faces]
The unit gives the case $j=0$. Use the left pushout of \lk{lemma.8.2.27}{Lemma\nobreakspace 8.2.27\null }. Write $\kappa^L_X$ for its leg $\Sigma(I\otimes X)\to I\otimes\Sigma X$. This leg is active on globes by even duality from \lk{lemma.4.3.22}{Lemma\nobreakspace 4.3.22\null } and preservation of activity under duality (\lk{section*.358}{Proposition\nobreakspace 4.2.2\null \nobreakspace\textup{{\textup  {(ii)}}\null }}). The left globe products are atoms by duality from \lk{lemma.4.3.21}{Lemma\nobreakspace 4.3.21\null }. Hence if $t_j$ is the atom mark of $L_j$, then $t_0$ is the unit mark and
\[
  t_j\simeq\kappa^L_{c_{j-1}}\circ\Sigma t_{j-1}\qquad(j\geq1)
\]
by activity, suspension compatibility and uniqueness of the atom mark (\lk{lemma.3.4.5}{Lemma\nobreakspace 3.4.5\null }).

The source and target of $\Sigma t_{j-1}$ are obtained by suspending the preceding face formula (\lk{proposition.4.1.11}{Proposition\nobreakspace 4.1.11\null }). On the suspended $0$ end of that formula, $\kappa^L_{c_{j-1}}$ is the first whiskering of \lk{lemma.8.2.27}{Lemma\nobreakspace 8.2.27\null }: its support is $C_0^+\circ_0 S_0$. It represents that marked composite because the long hom is the walking composition with the interval factor sent to the horizontal edge by the iterated collapse, as in \lk{lemma.4.3.22}{Lemma\nobreakspace 4.3.22\null }. The wedge includes inertly into $L_j$: the horizontal edge and the end copy of $c_j$ meet in their glued vertex, and their other generators occupy distinct slots in the generator formula of \lk{theorem.4.3.33}{Theorem\nobreakspace 4.3.33\null }. The same argument gives the inert inclusion of the opposite wedge. On each suspended positive-profile factor $\Sigma(I\otimes\partial_r^+c_{j-1})$, $0\leq r<j-1$, naturality identifies the restriction with the active map $\kappa^L_{c_r}$ followed by the inert inclusion $I\otimes\partial_{r+1}^+c_j\to L_j$. Inertness here is the free and inert assertion of \lk{theorem.4.3.33}{Theorem\nobreakspace 4.3.33\null } applied to the globe squares of \lk{lemma.4.3.19}{Lemma\nobreakspace 4.3.19\null }. Thus its support is the single factor $C_{r+1}^+$.

These factors glue along the shown faces: at the $r$th step with $r>0$, the positive $r$-face of the preceding composite is obtained by restricting $S_0$ to $\{0\}\otimes\partial_r^+c_j$ and leaving its lower cylinder factors. This is the negative $r$-face of $I\otimes\partial_r^+c_j$ by induction, using globularity, identity extension and the face formula for composites (\lk{section*.311}{Lemma\nobreakspace 3.4.1\null \nobreakspace\textup{{\textup  {(iii)}}\null }}). The commutation with the inclusions is the naturality of the left square along those face maps. Therefore the active-to-inert factorizations on the pieces give the active-to-inert factorization of the whole face: the active maps assemble by composition descent (\lk{section*.277}{Theorem\nobreakspace 3.2.3\null \nobreakspace\textup{{\textup  {(iii)}}\null }}), and the inclusion of the composite support into $L_j$ is the inert colimit of the pieces in the free-computad category (\lk{theorem.2.6.2}{Theorem\nobreakspace 2.6.2\null }). Uniqueness of factorization identifies it with $\partial_j^-L_j$.

For the positive face the second whiskering gives $S_1\circ_0 C_0^-$, and the naturality squares use the negative lower globe faces. The negative $r$-face of the preceding composite is obtained by restricting $S_1$ to $\{1\}\otimes\partial_r^-c_j$ and leaving the lower factors, so it is the positive $r$-face of $I\otimes\partial_r^-c_j$ by induction. The same composition descent and factorization then give $\partial_j^+L_j$ with the stated inclusions.
\end{proof}

\begin{proposition}[Reduced lax Gray cylinders are lax cylinder systems]
\label{prop:actnec-reduced-cylinder-faces}
Let $i\geq1$ and $D\in\Mol_i$.
\begin{enumerate}[label=\textup{(\roman*)}]
  \item\ilb{item:actnec-reduced-cylinder-faces-single}
  The tuple $(\overline{\Cyl}_i(D);\{\overline{\Cyl}_r(\partial_r^\epsilon D)\}_{1\leq r<i})$ is a lax cylinder system from $D^{(0)}=\overline{\operatorname{end}}_1^{(0)}(D)$ to $D^{(1)}=\overline{\operatorname{end}}_1^{(1)}(D)$ (\lk{definition.8.2.21}{Definition\nobreakspace 8.2.21\null }).
  \item\ilb{item:actnec-reduced-cylinder-faces-double}
  The half-cylinder inclusions $\overline{\operatorname{half}}_1,\overline{\operatorname{half}}_2$ identify $\overline{\Cyl}_i^{(2)}(D)\simeq\overline{\Cyl}_i(D)\circ_{\mathrm{lax}}\overline{\Cyl}_i(D)$ along $\overline{\operatorname{end}}_2^{(1)}(D)$ (\lk{definition.8.2.24}{Definition\nobreakspace 8.2.24\null }).
\end{enumerate}
\end{proposition}
\begin{proof}[prf:actnec-reduced-cylinder-faces]
For $m\in\{1,2\}$ and $X\in\Mol_k$, write $a_m(X)\colon c_{k+1}\to\overline{\Cyl}_k^{(m)}(X)$ for the mark, so that $a_2(X)=\overline{\operatorname{mid}}_k\circ a_1(X)$ (\lk{section*.864}{Proposition\nobreakspace 8.2.26\null \nobreakspace\textup{{\textup  {(iii)}}\null }}).
Suppress dimension inclusions, with which the reduced cylinders are compatible (\lk{proposition.4.3.6}{Proposition\nobreakspace 4.3.6\null }, \lk{lemma.4.3.20}{Lemma\nobreakspace 4.3.20\null }), and identity extensions.
Assertion~\lk{section*.868}{\textup{{\textup  {(i)}}\null }} uses Steps~1, 2 and~4, and assertion~\lk{section*.869}{\textup{{\textup  {(ii)}}\null }} uses all steps.

\emph{Step~1: the cylinders of globes are gaunt.}
Let $k\geq1$.
The zero skeleton of $c_k=\Sigma c_{k-1}$ is $\partial c_1$, so \lk{lemma.8.2.27}{Lemma\nobreakspace 8.2.27\null } gives $\overline{\Cyl}_k(c_k)\simeq\Sigma([1]\otimes c_{k-1})$ with the two ends in order.
By \lk{section*.860}{Lemma\nobreakspace 8.2.25\null \nobreakspace\textup{{\textup  {(iii)}}\null }}, $\overline{\Cyl}_k^{(2)}(c_k)$ is the pushout of two copies along the common end.
Tensoring $[1]\amalg_{[0]}[1]\simeq[2]$ with $c_{k-1}$ preserves this pushout (\lk{section*.51}{Proposition\nobreakspace 1.1.21\null \nobreakspace\textup{{\textup  {(ii)}}\null }}, \lk{lemma.4.3.20}{Lemma\nobreakspace 4.3.20\null }).
Suspension preserves it in bipointed categories (\lk{definition.4.1.3}{Definition\nobreakspace 4.1.3\null }), and the forgetful functor creates it (\lk{lemma.4.1.6}{Lemma\nobreakspace 4.1.6\null }).
Hence
\[
  \overline{\Cyl}_k^{(m)}(c_k)\simeq\Sigma([m]\otimes c_{k-1})\qquad(m=1,2).
\]
Even duality identifies $[m]\otimes c_{k-1}$ with $c_{k-1}\otimes[m]$ (\lk{section*.386}{Lemma\nobreakspace 4.3.14\null \nobreakspace\textup{{\textup  {(ii)}}\null }}, \lk{section*.357}{Proposition\nobreakspace 4.2.2\null \nobreakspace\textup{{\textup  {(i)}}\null }}), which is gaunt (\lk{lemma.4.3.28}{Lemma\nobreakspace 4.3.28\null }).
By \lk{section*.336}{Lemma\nobreakspace 4.1.2\null \nobreakspace\textup{{\textup  {(i)}}\null }}, each level of the nerve of $\Sigma([m]\otimes c_{k-1})$ is a disjoint union of points and of copies of a level of the nerve of $[m]\otimes c_{k-1}$.
It is therefore discrete, so $\Sigma([m]\otimes c_{k-1})$ is gaunt (\lk{theorem.A.3.10}{Theorem\nobreakspace A.3.10\null }), and we may compute with strict cells in it.

\emph{Step~2: the faces of $a_1(c_k)$.}
For $1\leq r<k$ let $v_{r,\epsilon}=\overline{\Cyl}_k(\sigma_r^\epsilon)\circ a_1(c_r)$, an $(r+1)$-cell of $\overline{\Cyl}_k(c_k)$.
With the notation of \lk{notation.8.2.20}{Notation\nobreakspace 8.2.20\null } for cells,
\[
  \partial_k^-a_1(c_k)=\mathcal L_{1,k}\bigl(\overline{\operatorname{end}}_1^{(0)};v\bigr),
  \qquad
  \partial_k^+a_1(c_k)=\mathcal R_{1,k}\bigl(\overline{\operatorname{end}}_1^{(1)};v\bigr).
\]
Indeed, the suspension of the atom $[1]\otimes c_{k-1}$ is an atom with the suspended mark (\lk{proposition.4.1.11}{Proposition\nobreakspace 4.1.11\null }), which is $a_1(c_k)$ by \lk{section*.862}{Proposition\nobreakspace 8.2.26\null \nobreakspace\textup{{\textup  {(i)}}\null }} and \lk{lemma.3.4.5}{Lemma\nobreakspace 3.4.5\null }.
Suspending the two faces of \lk{proposition.8.2.28}{Proposition\nobreakspace 8.2.28\null } shifts direction $r-1$ to $r$ (\lk{lemma.4.1.5}{Lemma\nobreakspace 4.1.5\null }).
The naturality and endpoint clauses of \lk{lemma.8.2.27}{Lemma\nobreakspace 8.2.27\null } identify the suspended terms with the cells $v_{r,\epsilon}$ and the two ends.

\emph{Step~3: $a_2(c_i)$ is a lax composite.}
In $\overline{\Cyl}_i^{(2)}(c_i)$ put $x=\overline{\operatorname{half}}_1\circ a_1(c_i)$, $y=\overline{\operatorname{half}}_2\circ a_1(c_i)$, $x_{r,\epsilon}=\overline{\operatorname{half}}_1\circ v_{r,\epsilon}$ and $y_{r,\epsilon}=\overline{\operatorname{half}}_2\circ v_{r,\epsilon}$.
By Step~2 and naturality of the halves, these cells satisfy the boundary equations of composable lax cylinder systems from $\overline{\operatorname{end}}_2^{(0)}$ to $\overline{\operatorname{end}}_2^{(1)}$ and from $\overline{\operatorname{end}}_2^{(1)}$ to $\overline{\operatorname{end}}_2^{(2)}$.
The proof of \lk{lemma.8.2.23}{Lemma\nobreakspace 8.2.23\null } uses only the faces of identities and composites, interchange and associativity, which hold for the cells of a strict category.
It therefore gives a cell
\[
  z_i=\cW_i^{\mathrm{hi}}(y)\circ_i\cW_i^{\mathrm{lo}}(x),
  \qquad
  \partial_i^-z_i=\mathcal L_{1,i}\bigl(\overline{\operatorname{end}}_2^{(0)};C\bigr),
  \qquad
  \partial_i^+z_i=\mathcal R_{1,i}\bigl(\overline{\operatorname{end}}_2^{(2)};C\bigr),
\]
where $C_{r,\epsilon}=\overline{\Cyl}_i^{(2)}(\sigma_r^\epsilon)\circ z_r$, since $\overline{\Cyl}_i^{(2)}(\sigma_r^\epsilon)$ preserves the halves and the cells of lower faces.

We prove $a_2(c_i)=z_i$ by induction on $i\geq1$.
By \lk{construction.8.2.19}{Construction\nobreakspace 8.2.19\null } and the induction hypothesis,
\[
  \overline{\operatorname{mid}}_i\circ\overline{\operatorname{end}}_1^{(h)}=\overline{\operatorname{end}}_2^{(2h)},
  \qquad
  \overline{\operatorname{mid}}_i\circ v_{r,\epsilon}=\overline{\Cyl}_i^{(2)}(\sigma_r^\epsilon)\circ a_2(c_r)=C_{r,\epsilon}
  \quad(1\leq r<i).
\]
By Step~2, $a_2(c_i)=\overline{\operatorname{mid}}_i\circ a_1(c_i)$ and $z_i$ therefore have the same $i$-faces, so they agree on $\partial c_{i+1}$ (\lk{section*.57}{Lemma\nobreakspace 1.1.27\null \nobreakspace\textup{{\textup  {(i)}}\null }}).
Both go from the suspension point $-$ to $+$, and $\partial c_{i+1}\to c_{i+1}$ is the suspension of $\partial c_i\to c_i$ (\lk{lemma.4.1.5}{Lemma\nobreakspace 4.1.5\null }).
They thus correspond to two $i$-cells of $[2]\otimes c_{i-1}$ that agree on $\partial c_i$ (\lk{section*.337}{Lemma\nobreakspace 4.1.2\null \nobreakspace\textup{{\textup  {(ii)}}\null }}, \lk{proposition.4.1.4}{Proposition\nobreakspace 4.1.4\null }).
Even duality takes these to parallel $i$-cells of $c_{i-1}\otimes[2]$, which coincide by \lk{lemma.4.3.29}{Lemma\nobreakspace 4.3.29\null }.

\emph{Step~4: supports over $D$.}
Let $p\colon c_i\actto D$ be the mark.
The map $\overline{\Cyl}_i^{(m)}(p)$ is active and sends $a_m(c_i)$ to $a_m(D)$ (\lk{section*.862}{Proposition\nobreakspace 8.2.26\null \nobreakspace\textup{{\textup  {(i)}}\null }}).
Postcompose all cells of Steps~2 and~3 with it and take supports in $\overline{\Cyl}_i^{(m)}(D)$.
These supports are coherent on the whole diagram of cells and their common faces (\lk{lemma.3.1.8}{Lemma\nobreakspace 3.1.8\null }).
The support of a composite is the composite of the supports, glued along the support of the common face, and the support of an identity is an identity extension (\lk{lemma.3.1.12}{Lemma\nobreakspace 3.1.12\null }, \lk{section*.277}{Theorem\nobreakspace 3.2.3\null \nobreakspace\textup{{\textup  {(iii)}}\null }}).

Let $u\colon c_k\to c_i$ be a signed face or the identity, and factor $pu$ as $c_k\xactto[p_X]X\xinertto[j]D$, so that $X$ is $\partial_k^\epsilon D$ or $D$.
By naturality,
\begin{equations*}[rL1rL]
  \overline{\Cyl}_i^{(m)}(p)\circ\overline{\operatorname{end}}_m^{(h)}\circ u&\simeq\overline{\operatorname{end}}_m^{(h)}\circ j\circ p_X,\\
  \overline{\Cyl}_i^{(m)}(p)\circ\overline{\Cyl}_i^{(m)}(u)\circ a_m(c_k)&\simeq\overline{\Cyl}_i^{(m)}(j)\circ a_m(X)&&(k\geq1),\\
  \overline{\Cyl}_i^{(2)}(p)\circ\overline{\operatorname{half}}_b\circ\overline{\Cyl}_i(u)\circ a_1(c_k)&\simeq\overline{\Cyl}_i^{(2)}(j)\circ\overline{\operatorname{half}}_b\circ a_1(X)&&(k\geq1,\;b=1,2).
\end{equations*}
On the right the marks are active and the remaining maps are inert (\lk{section*.858}{Lemma\nobreakspace 8.2.25\null \nobreakspace\textup{{\textup  {(i)}}\null }}, \lk{section*.864}{Proposition\nobreakspace 8.2.26\null \nobreakspace\textup{{\textup  {(iii)}}\null }}), so these are the supports.
They are coherent on nested faces (\lk{section*.88}{Proposition\nobreakspace 1.2.15\null \nobreakspace\textup{{\textup  {(vi)}}\null }}).

For $m=1$, the supports of the two formulas of Step~2 for $k=i$ are
\[
  \partial_i^-\overline{\Cyl}_i(D)\simeq\mathcal L_{1,i}\bigl(D^{(0)};Z\bigr),
  \qquad
  \partial_i^+\overline{\Cyl}_i(D)\simeq\mathcal R_{1,i}\bigl(D^{(1)};Z\bigr),
  \qquad
  Z_{r,\epsilon}=\overline{\Cyl}_r(\partial_r^\epsilon D).
\]
The supports of the formulas for $k<i$ give the same equations for the lower systems, over the common faces.
This proves~\lk{section*.868}{\textup{{\textup  {(i)}}\null }}.

For $m=2$, the supports of $x$ and $y$ are the two halves $\overline{\Cyl}_i(D)$ with common end $\overline{\operatorname{end}}_2^{(1)}(D)$, and those of $x_{r,\epsilon}$ and $y_{r,\epsilon}$ are the halves $\overline{\Cyl}_r(\partial_r^\epsilon D)$.
The gluings in the recursion for $z_i$ are those of \lk{lemma.8.2.23}{Lemma\nobreakspace 8.2.23\null }, so the support of $\overline{\Cyl}_i^{(2)}(p)\circ z_i$ is $\overline{\Cyl}_i(D)\circ_{\mathrm{lax}}\overline{\Cyl}_i(D)$, with the inclusions of the two halves.
By Step~3 this cell is $\overline{\Cyl}_i^{(2)}(p)\circ a_2(c_i)\simeq a_2(D)$, which is active, so its support is $\overline{\Cyl}_i^{(2)}(D)$.
This proves~\lk{section*.869}{\textup{{\textup  {(ii)}}\null }}.
\end{proof}

\begin{lemma}[A strict map from the globe cylinder to the next globe]
\label{lem:gray-campion-globe-collapse-map}
Let $i\geq1$ and $I=c_1$. Use Campion's tensor (\lk{proposition.A.8.7}{Proposition\nobreakspace A.8.7\null }).
There is a map
\[
  f_i\colon I\otimes c_i\longrightarrow c_{i+1}
\]
whose restriction to end $0$ is $\sigma_i^-$ and whose restriction to end $1$ is $\sigma_i^+$.
Over $\partial c_i$, its restriction to $I\otimes\partial c_i$ is the projection to $\partial c_i$ followed by the common lower-face inclusion into $c_{i+1}$.
The strict top basis atom of $I\otimes c_i$ maps to the nonidentity top cell of $c_{i+1}$.
\end{lemma}
\begin{proof}[prf:gray-campion-globe-collapse-map]
Use the identification $I\otimes c_i\simeq\nu(G[1]\otimes G[i])$ on the strict site, with its naturality for strict maps (\lk{proposition.4.3.13}{Proposition\nobreakspace 4.3.13\null }, \cite[{Example~3.2}]{Cam23b}, \lk{proposition.A.8.3}{Proposition\nobreakspace A.8.3\null }).
Write $v_0,v_1$ for the interval vertices, $e$ for its edge with $de=v_1-v_0$, and $u$ for the top basis of $G[i]$ (\lk{proposition.4.3.25}{Proposition\nobreakspace 4.3.25\null }).
Write $u^-,u^+$ for the two degree-$i$ basis elements of $G[i+1]$, and $w$ for its top basis.
For a lower basis $a$ of $G[i]$, write $a'$ for the corresponding common lower basis of $G[i+1]$.
Define a map of graded groups $\phi_i\colon G[1]\otimes G[i]\to G[i+1]$ on basis elements by
\[
\begin{aligned}
  \phi_i(v_0\otimes u)&=u^-,
  &\qquad \phi_i(v_1\otimes u)&=u^+,
  \\
  \phi_i(v_b\otimes a)&=a'\quad(b=0,1),
  &\phi_i(e\otimes a)&=0,
  \\
  \phi_i(e\otimes u)&=w.
\end{aligned}
\]
This map preserves the positive submonoids and the augmentation. On each vertex copy it is the chain map of the corresponding signed face.
With Steiner's tensor differential $d(x\otimes y)=dx\otimes y+(-1)^{\deg(x)}x\otimes dy$ (\cite[{Example~3.10 and Proposition~7.2}]{Ste04}), the differential of $e\otimes a$ maps to
\[
  \phi_i\big((v_1-v_0)\otimes a-e\otimes da\big)=0 .
\]
Since $du$ is a difference of lower basis elements, $\phi_i(e\otimes du)=0$, so $\phi_i(d(e\otimes u))=u^+-u^-=dw$.
Thus $\phi_i$ defines a morphism of augmented directed complexes and hence a strict functor by $\nu$ (\lk{notation.4.3.23}{Notation\nobreakspace 4.3.23\null }).
Its nerve gives $f_i$.

For each proper globular face $c_j\to c_i$, its map of complexes sends all basis elements into the lower part of $G[i]$.
On $G[1]\otimes G[j]$ the formula for $\phi_i$ is therefore the interval augmentation followed by the corresponding globular face inclusion.
Under the strict-site identification this is the ordinal projection followed by the common face of the two ends.
The diagram of proper faces presents $\partial c_i$ by \lk{notation.1.1.26}{Notation\nobreakspace 1.1.26\null }, and $I\otimes(-)$ preserves its colimit by \lk{lemma.4.3.20}{Lemma\nobreakspace 4.3.20\null }.
The restrictions just computed consequently give the asserted identity over $\partial c_i$.
Finally the top basis $e\otimes u$ gives the strict atom $\langle e\otimes u\rangle$ by the unital basis theorem (\lk{proposition.A.8.2}{Proposition\nobreakspace A.8.2\null }, \cite[{Example~3.10}]{Ste04}).
Its top chain maps to $w$, so its image is the nonidentity top cell of the strict globe $c_{i+1}$ (\lk{proposition.4.3.24}{Proposition\nobreakspace 4.3.24\null }, \lk{notation.1.1.10}{Notation\nobreakspace 1.1.10\null }).
\end{proof}

\begin{proposition}[The globe quotient identifies the signed ends]
\label{prop:gray-campion-globe-collapse}
Let $i\geq1$, $I=c_1$ and $D_i=\partial c_i$.
Let $f_i$ be the map of \lk{lemma.8.2.30}{Lemma\nobreakspace 8.2.30\null } and $t\colon c_{i+1}\to I\otimes c_i$ the attaching cell of \lk{lemma.4.3.19}{Lemma\nobreakspace 4.3.19\null }.
The map $f_i$ induces an equivalence in $\Catn{i+1}$,
\[
  (I\otimes c_i)\amalg_{I\otimes D_i}D_i
    \longrightarrow c_{i+1},
\]
where $I\otimes D_i\to D_i$ is the ordinal projection.
It sends the two endpoint maps from $c_i$ to the negative and positive $i$-faces, respectively.
The attaching cell $t$ maps to $\id_{c_{i+1}}$.
The map from the quotient to $c_i$ induced by the ordinal projection is the unit $\walkingid\colon c_{i+1}\to c_i$.
\end{proposition}
\begin{proof}[prf:gray-campion-globe-collapse]
Let $E=\partial c_1$ and
\[
  L_i=(E\otimes c_i)\amalg_{E\otimes D_i}(I\otimes D_i).
\]
The attaching square of \lk{lemma.4.3.19}{Lemma\nobreakspace 4.3.19\null } gives
\[
  I\otimes c_i\simeq L_i\amalg_{\partial c_{i+1}}c_{i+1},
\]
with attaching map $\alpha\colon\partial c_{i+1}\to L_i$.
The restrictions of $f_i$ in \lk{lemma.8.2.30}{Lemma\nobreakspace 8.2.30\null } identify its map on $L_i$ with the composite of the boundary inclusion $j\colon\partial c_{i+1}\to c_{i+1}$ and the canonical collapse map
\[
  L_i\longrightarrow L_i\amalg_{I\otimes D_i}D_i
     \simeq c_i\amalg_{D_i}c_i\simeq\partial c_{i+1}.
\]
The first comparison uses the tensor unit and preservation of coproducts. The second follows by taking the colimit of the two hemispheres in \lk{notation.1.1.26}{Notation\nobreakspace 1.1.26\null }. The order is end $0$ followed by end $1$.

We claim $f_it=\id_{c_{i+1}}$.
A map from $c_{i+1}$ to the strict globe $c_{i+1}$ either sends the top cell to an identity cell or is the identity, since the globe is generated by its unique nonidentity $(i+1)$-cell and its faces (\lk{notation.1.1.10}{Notation\nobreakspace 1.1.10\null }, \lk{theorem.A.3.10}{Theorem\nobreakspace A.3.10\null }).
In the first case the map factors through $\partial c_{i+1}$.
The boundary inclusion identifies $\partial c_{i+1}$ with the right $i$-truncation of $c_{i+1}$ by the lower computad of \lk{lemma.2.1.9}{Lemma\nobreakspace 2.1.9\null } and the truncation description of \lk{definition.2.1.2}{Definition\nobreakspace 2.1.2\null } and \lk{corollary.2.4.1}{Corollary\nobreakspace 2.4.1\null }.
Hence the compatibility of the two maps into $c_{i+1}$ on the attaching boundary lifts along $j$, by the right-truncation adjunction (\lk{section*.54}{Proposition\nobreakspace 1.1.24\null \nobreakspace\textup{{\textup  {(i)}}\null }}).
The attaching pushout would give a factorization of $f_i$ through $\partial c_{i+1}$.
Such a factorization sends every $(i+1)$-cell to an identity, which contradicts the image of the strict top basis atom given by \lk{lemma.8.2.30}{Lemma\nobreakspace 8.2.30\null }.
This proves the claim.

The collapse of $L_i$ therefore sends $\alpha$ to the identity of $\partial c_{i+1}$, by cancellation against $j$ on maps from $\partial c_{i+1}$, using the same truncation adjunction.
Pushing the attaching square out along $I\otimes D_i\to D_i$ now attaches $c_{i+1}$ to its own boundary by the identity.
This identifies the quotient with $c_{i+1}$ by the map induced by $f_i$, under the two signed ends.
The ordinal projection from the quotient to $c_i$ restricts to the identity on either end. By \lk{lemma.1.1.32}{Lemma\nobreakspace 1.1.32\null }, the unique such cell up to contractible choice is $\walkingid$.
\end{proof}

\begin{proposition}[Collapsing the lower cylinder of an atom gives $\At(A,A)$]
\label{prop:actnec-identity-atom-collapse}
Let $i\geq1$ and let $A\in\Mol_i$ be an $i$-atom.
Then the pushout along $\overline{\pi}_{\mathrm{cyl}}\colon\overline{\Cyl}_i(A_{<i})\actto\iota(A_{<i})$ (\lk{construction.8.2.19}{Construction\nobreakspace 8.2.19\null }) yields an equivalence in $\Catn{i+1}$,
\[
  \overline{\Cyl}_i(A)\mathop{\amalg}_{\overline{\Cyl}_i(A_{<i})}\iota(A_{<i})\;\simeq\;\At(A,A),
\]
identifying $\overline{\operatorname{end}}_1^{(0)},\overline{\operatorname{end}}_1^{(1)}\colon\iota A\inertto\At(A,A)$ with the two $i$-faces and $\overline{\pi}_{\mathrm{cyl}}\colon\At(A,A)\actto\iota A$ with the fold frame.
\end{proposition}
\begin{proof}[prf:actnec-identity-atom-collapse]
Write $B=A_{<i}$, $I=c_1$ and $D_i=\partial c_i$, and put $C=\overline{\Cyl}_i$ and $\pi=\overline{\pi}_{\mathrm{cyl}}$ (\lk{construction.8.2.19}{Construction\nobreakspace 8.2.19\null }). Write $A=B\amalg_{D_i}c_i$, as in \lk{definition.3.3.1}{Definition\nobreakspace 3.3.1\null }.
Since $i\geq1$, the inclusion $\iota B\to\iota A$ is an equivalence on right $0$-truncation by \lk{corollary.2.4.1}{Corollary\nobreakspace 2.4.1\null }.
Pasting the pushouts defining $C(B)$ and $C(A)$ thus gives, in $\Catn{i+1}$ and using the dimension inclusions implicitly,
\[
 C(A)\amalg_{C(B)} B\simeq (I\otimes A)\amalg_{I\otimes B}B .
\]
Indeed $C(A)$ is the pushout of $I\otimes A$ and $C(B)$ over $I\otimes B$, since the two reductions crush the same $I\otimes B_{\leq0}$ to $B_{\leq0}$.
The map $C(B)\to B$ restricts to the ordinal projection on $I\otimes B$.
The tensor preserves the atom attachment by \lk{lemma.4.3.20}{Lemma\nobreakspace 4.3.20\null }.
Pushout pasting and \lk{proposition.8.2.31}{Proposition\nobreakspace 8.2.31\null } therefore identify this quotient with
\[
  (I\otimes c_i)\amalg_{I\otimes D_i}B
    \simeq c_{i+1}\amalg_{D_i}B
    \simeq c_{i+1}\amalg_{\partial c_{i+1}}(A\amalg_B A).
\]
For the last comparison, $\partial c_{i+1}=c_i\amalg_{D_i}c_i$ and $A=B\amalg_{D_i}c_i$, with the common boundary maps. The composite comparison on the two endpoint copies is then the signed order from \lk{proposition.8.2.31}{Proposition\nobreakspace 8.2.31\null }.

The boundary $A\amalg_B A$ is free in dimension $i$ since the span is inert and is computed on computads (\lk{theorem.2.6.2}{Theorem\nobreakspace 2.6.2\null }, \lk{lemma.2.1.7}{Lemma\nobreakspace 2.1.7\null }).
The map from $\partial c_{i+1}$ is active because the two marks and the boundary profile are active and activity is closed under colimits (\lk{section*.90}{Corollary\nobreakspace 1.2.16\null \nobreakspace\textup{{\textup  {(i)}}\null }}).
These are the two signed faces of the resulting profile by \lk{section*.276}{Theorem\nobreakspace 3.2.3\null \nobreakspace\textup{{\textup  {(ii)}}\null }}, so \lk{definition.3.3.1}{Definition\nobreakspace 3.3.1\null } identifies the last object with the stated atom.
Finally the projection is induced by the inclusion of $B$ and the ordinal projection on $I\otimes c_i$ followed by the mark $c_i\to A$.
Under the globe quotient this becomes $\walkingid$ followed by the mark. The restrictions to the two copies of $A$ are the identities by the pushout formulas.
\end{proof}

\begin{construction}[The punctured pushout]
\label{con:actnec-punctured-pushout}
Let $n\geq2$, and put $i=n-1$, $R=\overline{\Cyl}_i\colon\Free_i\to\Free_n$ and $\pi=\overline{\pi}_{\mathrm{cyl}}\colon R\Rightarrow\iota$ (\lk{construction.8.2.19}{Construction\nobreakspace 8.2.19\null }).
For $b\geq0$ and $F\in\Nest_{i,b}$ with punctured subdiagram $F_{\mathrm{ext}}^-\inertto F$ (\lk{construction.8.2.16}{Construction\nobreakspace 8.2.16\null }), form the pointwise pushout in $\Fun(T_b,\Catn{n})$
\[
  U(F)=\iota(F_{\mathrm{ext}}^-)\mathop{\amalg}_{R(F_{\mathrm{ext}}^-)}R(F)
\]
along $\pi$ and the image under $R$ of the inclusion.
\end{construction}

\begin{lemma}[The punctured pushout is an unframed substitution diagram]
\label{lem:actnec-punctured-pushout-unframed}
Let $n\geq2$ and $i=n-1$, with $U$ as in \lk{construction.8.2.33}{Construction\nobreakspace 8.2.33\null }.
For $F\in\Nest_{i,b}$ and $0\leq l\leq b$ write $A_l=F(l,l)$, $B_l=(A_l)_{\leq i-1}$ and $Q_l=\At(A_l,A_l)$.
\begin{enumerate}[label=\textup{(\roman*)}]
  \item\ilb{item:actnec-punctured-pushout-unframed-values}
  There are natural equivalences
  \[
    U(F)(-1,s)\simeq\iota F(-1,s),
    \qquad
    U(F)(l,s)\simeq\iota F_{\mathrm{ext}}^-(l,s)\mathop{\amalg}_{\iota B_l}Q_l
    \qquad(0\leq l\leq s\leq b),
  \]
  where both maps out of $\iota B_l$ are inert.
  In particular $U(F)(l,l)\simeq Q_l$.
  \item\ilb{item:actnec-punctured-pushout-unframed-functor}
  $U$ is a simplicial functor $\Nest_{i,\bullet}\to\Nest_{n,\bullet}^{\mathrm{unfr}}$ (\lk{section*.818}{Definition\nobreakspace 8.2.2\null \nobreakspace\textup{{\textup  {(1)}}\null }}).
\end{enumerate}
\end{lemma}
\begin{proof}[prf:actnec-punctured-pushout-unframed]
\emph{Step~1: properties of the cylinder.}
The functor $R$ preserves inert pushouts (\lk{section*.858}{Lemma\nobreakspace 8.2.25\null \nobreakspace\textup{{\textup  {(i)}}\null }}) and active maps and sends molecules to molecules.
The transformation $\pi$ is objectwise active and sends the mark of $R(P)$ to the identity extension of the mark of $P$ (\lk{section*.862}{Proposition\nobreakspace 8.2.26\null \nobreakspace\textup{{\textup  {(i)}}\null }}, \lk{section*.864}{Proposition\nobreakspace 8.2.26\null \nobreakspace\textup{{\textup  {(iii)}}\null }}).
For an $i$-atom $A$ with $B=A_{\leq i-1}$, \lk{proposition.8.2.32}{Proposition\nobreakspace 8.2.32\null } gives a natural equivalence $\iota B\amalg_{R(B)}R(A)\simeq\At(A,A)$ under the two ends and over the fold to $\iota A$.
The map $\iota B\to\At(A,A)$ is inert, since it is the boundary inclusion into an end followed by the inclusion of that end.

\emph{Step~2: the values.}
Write $D=F_{\mathrm{ext}}^-$ and $H=U(F)$.
Since $D(-1,s)=F(-1,s)$, we have $H(-1,s)\simeq\iota F(-1,s)$.
For $0\leq l\leq s$, \lk{section*.846}{Lemma\nobreakspace 8.2.17\null \nobreakspace\textup{{\textup  {(i)}}\null }} gives $F(l,s)\simeq A_l\amalg_{B_l}D(l,s)$, so by Step~1
\[
  H(l,s)\simeq\iota D(l,s)\mathop{\amalg}_{R(B_l)}R(A_l)\simeq\iota D(l,s)\mathop{\amalg}_{\iota B_l}Q_l.
\]
Both maps out of $\iota B_l$ are inert, which proves~\lk{section*.874}{\textup{{\textup  {(i)}}\null }}.
Hence $H(l,s)$ is free and $Q_l\to H(l,s)$ is inert (\lk{lemma.2.1.7}{Lemma\nobreakspace 2.1.7\null }, \lk{theorem.2.6.2}{Theorem\nobreakspace 2.6.2\null }).
This is~\lk{section*.668}{\textup{{\textup  {(3)}}\null }}.

\emph{Step~3: the pushout condition~\lk{section*.666}{\textup{{\textup  {(1)}}\null }}.}
Let $-1\leq r\leq l\leq s\leq b$ with $l\geq0$.
The functors $R$ and $\iota$ preserve the two pushouts of \lk{section*.846}{Lemma\nobreakspace 8.2.17\null \nobreakspace\textup{{\textup  {(i)}}\null }}.
Hence the squares with vertices $(l,l)$, $(r,l)$, $(l,s)$, $(r,s)$ of $\iota D$ and $R(D)$ are pushouts, and so is that of $R(F)$, because
\[
  R(F(l,s))\mathop{\amalg}_{R(A_l)}R(F(r,l))\simeq R(D(l,s))\mathop{\amalg}_{R(B_l)}R(F(r,l))\simeq R(F(r,s)).
\]
Pushouts commute with pushouts, so the square of $H$ is a pushout.

\emph{Step~4: $Q_l\to H(r,l)$ is active.}
Let $p\colon R(F)\to H$ be the pushout leg, and let $t\colon A_l\to F(r,l)$ and $v\colon Q_l\to H(r,l)$ be the structure maps.
Each component of $p$ is a cobase change of a component of $\pi$, so it is active (\lk{section*.90}{Corollary\nobreakspace 1.2.16\null \nobreakspace\textup{{\textup  {(i)}}\null }}).
The frame $t$ preserves marks, so it is active, and so is $R(t)$.
Hence $vp_{l,l}\simeq p_{r,l}R(t)$ is active, and $v$ is active by cancellation (\lk{section*.86}{Proposition\nobreakspace 1.2.15\null \nobreakspace\textup{{\textup  {(iv)}}\null }}).

\emph{Step~5: $v$ is computadic through dimension $i-1=\max(0,n-2)$.}
Let $h\colon\iota D\to H$ be the other pushout leg.
It is an equivalence through dimension $i-1$.
At $(-1,s)$ it is an equivalence.
At $(a,s)$ with $a\geq0$ it is the cobase change of $\iota B_a\to Q_a$, which adjoins two generators of dimension $i$ and one of dimension $i+1$, and truncation preserves this computad pushout (\lk{lemma.2.1.7}{Lemma\nobreakspace 2.1.7\null }, \lk{corollary.2.4.1}{Corollary\nobreakspace 2.4.1\null }).
Let $g\colon B_l\to D(r,l)$ be the structure map, which is inert by \lk{section*.846}{Lemma\nobreakspace 8.2.17\null \nobreakspace\textup{{\textup  {(i)}}\null }}.
Then $vh_{l,l}\simeq h_{r,l}\circ\iota(g)$ identifies $v_{\leq i-1}$ with $\iota(g)_{\leq i-1}$, which is inert (\lk{section*.94}{Lemma\nobreakspace 1.2.17\null \nobreakspace\textup{{\textup  {(ii)}}\null }}, \lk{section*.93}{Lemma\nobreakspace 1.2.17\null \nobreakspace\textup{{\textup  {(i)}}\null }}).

\emph{Step~6: functoriality.}
A morphism $F\to F'$ of $\Nest_{i,b}$ preserves the marks of the atoms $A_l$, so $A_l\to A_l'$ is active.
By naturality of $p$ and cancellation as in Step~4, $Q_l\to Q_l'$ is active, so it preserves the atom mark (\lk{lemma.3.4.5}{Lemma\nobreakspace 3.4.5\null }).
These marks are functorial by \lk{section*.654}{Lemma\nobreakspace 7.1.19\null \nobreakspace\textup{{\textup  {(ii)}}\null }}.
Finally, $U$ is simplicial, since puncturing commutes with the operators $T_\theta^*$ (\lk{section*.847}{Lemma\nobreakspace 8.2.17\null \nobreakspace\textup{{\textup  {(ii)}}\null }}) and the pushout is pointwise.
\end{proof}

\begin{construction}[Identity extension of occurrence categories]
\label{con:actnec-identity-extension}
For $n=1$, let $J_0^1\colon\Mol_0^+\simeq\ast\to\Mol_1^+\simeq\Delta$ (\lk{convention.7.1.47}{Convention\nobreakspace 7.1.47\null }, \lk{corollary.7.3.17}{Corollary\nobreakspace 7.3.17\null }) pick the identity molecule $(c_0,\walkingid\colon c_1\to c_0)$, that is, $[0]\in\Delta$.
For $n\geq2$, let
\[
  J_{n-1}^n=U^+\colon\Mol_{n-1}^+\longrightarrow\Mol_n^+
\]
be the occurrence extension (\lk{section*.830}{Construction\nobreakspace 8.2.8\null \nobreakspace\textup{{\textup  {(1)}}\null }}) of the simplicial functor $U\colon\Nest_{n-1,\bullet}\to\Nest_{n,\bullet}^{\mathrm{unfr}}$ of \lk{lemma.8.2.34}{Lemma\nobreakspace 8.2.34\null }.
\end{construction}

\begin{proposition}[Identity extension is fully faithful]
\label{prop:actnec-identity-extension}
For every $n\geq1$, the construction of \lk{construction.8.2.35}{Construction\nobreakspace 8.2.35\null } defines a functor $J_{n-1}^n\colon\Mol_{n-1}^+\to\Mol_n^+$, and:
\begin{enumerate}[label=\textup{(\roman*)}]
  \item\ilb{item:actnec-identity-extension-ff}
  $J_{n-1}^n$ is fully faithful, with essential image the full subcategory spanned by the identity molecules $\walkingid^*P$ ($P\in\Mol_{n-1}$).
  \item\ilb{item:actnec-identity-extension-realize}
  $J_{n-1}^n$ extends $\walkingid^*\colon\Mol_{n-1}\hookrightarrow\Mol_n$ (\lk{section*.278}{Theorem\nobreakspace 3.2.3\null \nobreakspace\textup{{\textup  {(iv)}}\null }}) and satisfies $\rho_n\circ J_{n-1}^n\simeq\iota\circ\rho_{n-1}$; on active molecules it precomposes the mark with the globular identity collapse.
  \item\ilb{item:actnec-identity-extension-classes}
  $J_{n-1}^n$ preserves and reflects active and inert morphisms.
  \item\ilb{item:actnec-identity-extension-slices}
  For every $Y\in\Mol_{n-1}$, $J_{n-1}^n$ induces an equivalence of inert atomic slices
  \[
    (\Atom_{n-1})_{/\Gen(Y)}\xrightarrow{\ \simeq\ }(\Atom_n)_{/\Gen(J_{n-1}^nY)}.
  \]
\end{enumerate}
\end{proposition}
\begin{proof}[prf:actnec-identity-extension]
For $n=1$, $\Mol_0^+\simeq\ast$ and $\Mol_1^+\simeq\Delta$ (\lk{convention.7.1.47}{Convention\nobreakspace 7.1.47\null }, \lk{corollary.7.3.17}{Corollary\nobreakspace 7.3.17\null }), and $J_0^1$ picks $[0]$.
This is fully faithful with image the identity molecules, has the indicated realization, and preserves and reflects both arrow classes.
Assume $n\geq2$, put $i=n-1$, and keep the notation of \lk{construction.8.2.33}{Construction\nobreakspace 8.2.33\null } and \lk{lemma.8.2.34}{Lemma\nobreakspace 8.2.34\null }.

\emph{Step~1: active arrows and realization.}
Let $(Y,y)\in\Mol_i$ correspond to the frame $t\colon(A,a)\to Y$ in $\Nest_{i,0}$.
Then $U(t)\colon\At(A,A)\to\iota Y$ is the fold to $\iota A$ followed by $\iota t$, and it sends the mark to $1_y=y\circ\walkingid$.
By \lk{section*.835}{Lemma\nobreakspace 8.2.9\null \nobreakspace\textup{{\textup  {(iii)}}\null }}, $J_{n-1}^n$ restricts on $\Mol_i$ to $\walkingid^*\colon\Mol_i\hookrightarrow\Mol_n$, which is fully faithful with image the identity molecules (\lk{section*.278}{Theorem\nobreakspace 3.2.3\null \nobreakspace\textup{{\textup  {(iv)}}\null }}).
By \lk{section*.834}{Lemma\nobreakspace 8.2.9\null \nobreakspace\textup{{\textup  {(ii)}}\null }} and \lk{section*.874}{Lemma\nobreakspace 8.2.34\null \nobreakspace\textup{{\textup  {(i)}}\null }}, $\rho_nJ_{n-1}^n\simeq\iota\rho_{n-1}$.
This proves~\lk{section*.878}{\textup{{\textup  {(ii)}}\null }}.

\emph{Step~2: occurrences in $Y$ and in $\iota Y$.}
Let $x\colon c_i\to Y$ be a cell.
Consider an occurrence at $x$, given by $F\in\Nest_{i,1}$ with $F(-1,1)=Y$.
Write
\[
  \dg{106}{60.3492pt}{23.1527pt}{24.51236pt}
\]
for its substitution square, with $A=F(0,0)$, $S=F(0,1)$ and $X=F(-1,0)$.
Let $a$, $s$ and $y$ be the marks of $A$, $S$ and $Y$, put $e=u(a)$ and $B=A_{\leq i-1}$, and let $\iota_A\colon B\inertto A$, $k^-\colon S^-\inertto S$ and $r\colon B\inertto S^-$ be as in \lk{construction.7.1.7}{Construction\nobreakspace 7.1.7\null }.
Then $j(e)\simeq x$ and $j(s)\simeq y$.
By \lk{section*.690}{Corollary\nobreakspace 7.2.4\null \nobreakspace\textup{{\textup  {(ii)}}\null }}, the occurrences at $x$ form the space $\Lift_i(Y;x,y)$, and those of $(\iota Y,1_y)$ at $1_x$ form $\Lift_n(\iota Y;1_x,1_y)$.
By \lk{section*.181}{Theorem\nobreakspace 2.4.13\null \nobreakspace\textup{{\textup  {(d)}}\null }}, identity linearization is an equivalence
\[
  \ell_{Y,x}\colon\Lift_i(Y;x,y)\xrightarrow{\ \simeq\ }\Lift_n(\iota Y;1_x,1_y).
\]
We show that $J_{n-1}^n$ induces $\ell_{Y,x}$ on occurrences.
All constructions below are functorial in $F$, so it suffices to treat one occurrence.
\begin{enumerate}[label=\textup{(\alph*)}]
  \item \emph{The lift in $S$.}
  By \lk{section*.874}{Lemma\nobreakspace 8.2.34\null \nobreakspace\textup{{\textup  {(i)}}\null }}, $U(F)(0,1)\simeq\iota S^-\amalg_{\iota B}\At(A,A)$.
  Let
  \[
    q\colon U(F)(0,1)\longrightarrow(\iota S)[\epsilon_e]
  \]
  be $k^-$ on $\iota S^-$ and, on $\At(A,A)$, the fold followed by $u$ on the boundary and $\epsilon_e$ on the top generator, glued over $\iota B$ by $k^-r\simeq u\iota_A$.
  The composite $\pi_{\epsilon_e}q\colon U(F)(0,1)\to\iota S$ is induced by $\pi_S$, so it sends the mark of $U(F)(0,1)$ to $1_s$.
  Since the only top generator goes to $\epsilon_e$, the image of the mark under $q$ has degree one in $\epsilon_e$ (\lk{lemma.3.4.3}{Lemma\nobreakspace 3.4.3\null }, \lk{lemma.2.4.16}{Lemma\nobreakspace 2.4.16\null }), so it lies in $\Lift_n(\iota S;1_e,1_s)\simeq\Lift_i(S;e,s)$.
  This space is contractible (\lk{theorem.7.2.35}{Theorem\nobreakspace 7.2.35\null }, \lk{section*.690}{Corollary\nobreakspace 7.2.4\null \nobreakspace\textup{{\textup  {(ii)}}\null }}).
  Hence the image is $\ell_{S,e}(\hat s)$ for the unique $\hat s\in\Lift_i(S;e,s)$.
  \item \emph{The lift in $Y$.}
  Let $j^+\colon S[e^+]\to Y[x^+]$ and $j^\epsilon\colon(\iota S)[\epsilon_e]\to(\iota Y)[\epsilon_x]$ be induced by $j$.
  By naturality of $\ell$ (\lk{section*.181}{Theorem\nobreakspace 2.4.13\null \nobreakspace\textup{{\textup  {(d)}}\null }}), $j^\epsilon$ sends $\ell_{S,e}(\hat s)$ to $\ell_{Y,x}(j^+\hat s)$.
  The lift $\hat s$ is the image of $s$ under the inert map $S\simeq S^-\amalg_BA\to S[e^+]$ sending $e$ to $e^+$.
  Its composite with $j^+$ is inert with hole $e$ over $x^+$, and its retraction to $Y$ is $j$, so $j^+\hat s$ is the lift corresponding to the given occurrence (\lk{proposition.7.2.3}{Proposition\nobreakspace 7.2.3\null }).
  \item \emph{The reflected context.}
  By \lk{section*.827}{Proposition\nobreakspace 8.2.6\null \nobreakspace\textup{{\textup  {(ii)}}\null }},
  \[
    L_1(U(F))(0,1)\simeq\iota S^-\mathop{\amalg}_{\iota B}\At(X,X),
  \]
  with gluing map $\iota B\to\At(A,A)\to\At(X,X)$, and the unit $\eta$ is the identity on $\iota S^-$ and $\At(t,t)$ on $\At(A,A)$.
  Let
  \[
    k\colon L_1(U(F))(0,1)\longrightarrow(\iota Y)[\epsilon_x]
  \]
  be $jk^-$ on $\iota S^-$ and, on $\At(X,X)$, the fold followed by $w$ on the boundary and $\epsilon_x$ on the top generator, glued over $\iota B$ by $jk^-r\simeq ju\iota_A\simeq wt\iota_A$.
  It is induced by a map of computads, since $jk^-$ and $w$ are inert (\lk{proposition.7.1.8}{Proposition\nobreakspace 7.1.8\null }), so $k$ is inert (\lk{theorem.2.6.2}{Theorem\nobreakspace 2.6.2\null }, \lk{lemma.2.1.7}{Lemma\nobreakspace 2.1.7\null }).
  \item \emph{The comparison $k\eta\simeq j^\epsilon q$.}
  Both maps are $jk^-$ on $\iota S^-$.
  On $\At(A,A)$ they are the folds followed by $wt$ and by $ju$, with top generator $\epsilon_x$.
  The homotopy $ju\simeq wt$ of the substitution square identifies them, on the top generator through $j(e)\simeq w(t(a))$ (\lk{section*.636}{Proposition\nobreakspace 7.1.10\null \nobreakspace\textup{{\textup  {(iii)}}\null }}).
  On $\iota B$ this homotopy carries the gluing $jk^-r\simeq ju\iota_A$ of $j^\epsilon q$ to the gluing $jk^-r\simeq ju\iota_A\simeq wt\iota_A$ of $k\eta$.
  Hence $k\eta\simeq j^\epsilon q$.
  After composition with $\pi_{\epsilon_x}$ both maps are the structure map $U(F)(0,1)\to U(F)(-1,1)\simeq\iota Y$, so the equivalence respects the paths from the images of the mark to $1_y$.
\end{enumerate}
By~(a), (b) and~(d), $k$ sends the mark of $L_1(U(F))(0,1)$ to $\ell_{Y,x}(j^+\hat s)$.
Since the mark is active and $k$ is inert, they form the support of this lift (\lk{section*.88}{Proposition\nobreakspace 1.2.15\null \nobreakspace\textup{{\textup  {(vi)}}\null }}).
By \lk{proposition.7.2.3}{Proposition\nobreakspace 7.2.3\null }, the lift $\ell_{Y,x}(j^+\hat s)$ corresponds to the occurrence $L_1(U(F))$.

\emph{Step~3: conclusion.}
The identity collapse induces an equivalence $\Map(c_i,Y)\simeq\Map(c_n,\iota Y)$ (\lk{section*.55}{Proposition\nobreakspace 1.1.24\null \nobreakspace\textup{{\textup  {(ii)}}\null }}).
By Step~2, $J_{n-1}^n$ therefore induces an equivalence of occurrence spaces at every target $Y$.
Restriction to the last vertex is a left fibration whose fibres are the occurrence spaces (\lk{section*.674}{Proposition\nobreakspace 7.1.31\null \nobreakspace\textup{{\textup  {(ii)}}\null }}).
With Step~1, $L_\bullet U$ is thus an equivalence in degrees zero and one onto the full subcategories over the identity molecules, and by the Segal condition (\lk{section*.673}{Proposition\nobreakspace 7.1.31\null \nobreakspace\textup{{\textup  {(i)}}\null }}) in every degree.
The active--inert factorization of $\Mol_n^+$ restricts to the identity molecules, since the source of an inert arrow into an identity molecule has no $n$-generators and is an identity molecule by \lk{proposition.3.2.5}{Proposition\nobreakspace 3.2.5\null }.
By \lk{theorem.7.1.41}{Theorem\nobreakspace 7.1.41\null }, $J_{n-1}^n$ is the full inclusion of the identity molecules, which proves~\lk{section*.877}{\textup{{\textup  {(i)}}\null }}.
The active and inert classes are preserved by \lk{section*.833}{Lemma\nobreakspace 8.2.9\null \nobreakspace\textup{{\textup  {(i)}}\null }} and reflected by \lk{lemma.8.1.9}{Lemma\nobreakspace 8.1.9\null }, since $\iota$ reflects both classes (\lk{section*.97}{Lemma\nobreakspace 1.2.18\null \nobreakspace\textup{{\textup  {(i)}}\null }}, \lk{section*.94}{Lemma\nobreakspace 1.2.17\null \nobreakspace\textup{{\textup  {(ii)}}\null }}).
This proves~\lk{section*.879}{\textup{{\textup  {(iii)}}\null }}.

For every $Y\in\Mol_{n-1}$ the equality $\Gen(J_{n-1}^nY)=\Gen(Y)$ identifies the generator presheaves after dimension inclusion.
An atom admitting an inert map to $J_{n-1}^nY$ has effective dimension at most $n-1$, since an inert map induces a map on generator spaces and the target has no degree-$n$ generators.
Each such atom is an identity-extended atom by \lk{proposition.7.2.38}{Proposition\nobreakspace 7.2.38\null }.
Full faithfulness and reflection of inertness identify its inert maps with those into $Y$.
Therefore $J_{n-1}^n$ induces the asserted equivalence on atomic slices.
\end{proof}

\begin{remark}[Geometric stabilization]
\label{rem:actnec-geometric-identity-extension}
Under the equivalence of \lk{theorem.19.7.2}{Theorem\nobreakspace 19.7.2\null }, $J_{n-1}^n$ corresponds to $-\times\R$ with the trivial last coordinate (\lk{section*.2926}{Proposition\nobreakspace 25.2.7\null \nobreakspace\textup{{\textup  {(i)}}\null }}).
\end{remark}

\begin{definition}[Iterated identity extensions]
\label{def:actnec-identity-extension}
For $0\leq k\leq n$, write $J_k^n=J_{n-1}^n\circ\cdots\circ J_k^{k+1}\colon\Mol_k^+\hookrightarrow\Mol_n^+$ (with $J_n^n=\id$) for the iterated composite of the identity-extension functors of \lk{construction.8.2.35}{Construction\nobreakspace 8.2.35\null }.
For $W\in\Mol_k^+$, write $1_W=J_k^{k+1}(W)$ for its one-step identity extension.
\end{definition}

\section{Necklaces, generalized presentations, and active probes}\label{sec:actnec-necklaces}

We introduce the necklace functor $\NecOp$ and show that Segalification is its sequential colimit $\Lseg F\simeq\colim_{m\geq0}\NecOp^m F$ (\lk{theorem.8.3.15}{Theorem\nobreakspace 8.3.15\null }).
Passing to generalized presentations, we prove that active probes are initial among all generalized probes (\lk{theorem.8.3.25}{Theorem\nobreakspace 8.3.25\null }), so $(\NecOp F)(T)$ is computed over generalized active probes (\lk{corollary.8.3.26}{Corollary\nobreakspace 8.3.26\null }).

\begin{construction}[Augmented presheaves]
\label{con:actnec-augmented-presheaves}
For $n\geq0$, write $\yo\colon\Mol_n^+\hookrightarrow\PSh(\Mol_n^+)$ for the Yoneda embedding, and define the \emph{$\infty$-category of augmented presheaves} on $\Mol_n^+$ to be the comma $\infty$-category
\[
  \mathsf{Aug}(\Mol_n^+)
  =\Fun\bigl([1],\PSh(\Mol_n^+)\bigr)\mathop{\times}_{\ev_1,\PSh(\Mol_n^+)}\Mol_n^+,
\]
whose objects are triples $(N,B,\nu)$ consisting of $N\in\PSh(\Mol_n^+)$, $B\in\Mol_n^+$, and an augmentation $\nu\colon N\to \yo B$.
\end{construction}

\begin{lemma}[Mapping spaces in $\mathsf{Aug}(\Mol_n^+)$]
\label{lem:actnec-augmented-mapping-spaces}
For all $(N,B,\nu),(N',B',\nu')\in\mathsf{Aug}(\Mol_n^+)$ (\lk{construction.8.3.1}{Construction\nobreakspace 8.3.1\null }), there is a natural equivalence
\[
  \Map_{\mathsf{Aug}(\Mol_n^+)}\bigl((N,B,\nu),(N',B',\nu')\bigr)
  \;\simeq\;
  \Map_{\PSh(\Mol_n^+)}(N,N')\mathop{\times}_{\Map_{\PSh(\Mol_n^+)}(N,\yo B')}\Map_{\Mol_n^+}(B,B').
\]
\end{lemma}
\begin{proof}[prf:actnec-augmented-mapping-spaces]
Applying \cite[{Proposition~5.1}]{HGN17} to $\Fun([1],\PSh(\Mol_n^+))$ and pulling back along the Yoneda embedding $\yo\colon\Mol_n^+\hookrightarrow\PSh(\Mol_n^+)$ identifies the mapping space in the comma category with the pullback of
\begin{equations*}[rL]
  \Map_{\PSh(\Mol_n^+)}(N,N')&\longrightarrow\Map_{\PSh(\Mol_n^+)}(N,\yo B'),\\
  \Map_{\Mol_n^+}(B,B')
  \xrightarrow[\;\simeq\;]{\;\yo_*\;}
  \Map_{\PSh(\Mol_n^+)}(\yo B,\yo B')
  &\xrightarrow{\;\nu^*\;}
  \Map_{\PSh(\Mol_n^+)}(N,\yo B').
\end{equations*}
\end{proof}

\begin{definition}[Necklaces and atomic cores]
\label{def:actnec-necklaces}
Let $n\geq0$, and let $f\colon A\actto B$ be an active morphism of $\Mol_n^+$.
For each atom $\lambda\colon A_\lambda\inertto A$ in $(\Atom_n)_{/\Gen(A)}\simeq(\Atom_n)_{/A}$ (\lk{proposition.7.2.38}{Proposition\nobreakspace 7.2.38\null }), write $f\lambda\inertto B$ for the inert factor of $f\circ\lambda$ in $\Mol_n^+$ (\lk{lemma.1.3.3}{Lemma\nobreakspace 1.3.3\null }).
The \emph{necklace} of $f$ is the augmented presheaf
\[
  N_f=\colim_{\lambda\in(\Atom_n)_{/\Gen(A)}}\yo(f\lambda)\xrightarrow{\ \nu_f\ }\yo B.
\]
For every $B\in\Mol_n^+$, the \emph{atomic core} of $B$ is the necklace $\operatorname{Core}_B=N_{\id_B}\to \yo B$.
\end{definition}

\begin{definition}[The necklace category]
\label{def:actnec-necklace-category}
For $n\geq0$, let $\cN_n\hookrightarrow\mathsf{Aug}(\Mol_n^+)$ be the full subcategory spanned by the representables $(\yo B,B,\id)$ ($B\in\Mol_n^+$) and the necklaces $(N_f,B,\nu_f)$ for all active morphisms $f\colon A\actto B$ of $\Mol_n^+$ (\lk{definition.8.3.3}{Definition\nobreakspace 8.3.3\null }).
Write $\operatorname{tgt}\colon\cN_n\to\Mol_n^+$ for the target projection $(N,B,\nu)\mapsto B$, and write $\operatorname{rep}\colon\Mol_n^+\hookrightarrow\cN_n$ for the representable section $B\mapsto(\yo B,B,\id)$.
\end{definition}

\begin{definition}[Probes and active probes]
\label{def:actnec-probes}
For $n\geq0$ and $T\in\Mol_n^+$, the $\infty$-category of \emph{probes} of $T$ is the pullback
\[
  \cJ(T)=\cN_n\mathop{\times}_{\Mol_n^+}(\Mol_n^+)_{T/}
\]
along $\operatorname{tgt}$ (\lk{definition.8.3.4}{Definition\nobreakspace 8.3.4\null }), whose objects are pairs $(T\xrightarrow{\alpha}B,\;N\xrightarrow{\nu}\yo B)$ with $(N,B,\nu)\in\cN_n$.
The full subcategory of \emph{active probes} of $T$ is $\cJ_{\Act}(T)=\cN_n\times_{\Mol_n^+}(\Mol_n^+)_{T/}^{\Act}$, spanned by those probes whose morphism $\alpha\colon T\actto B$ is active.
\end{definition}

\begin{definition}[The necklace functor]
\label{def:actnec-necklace-functor}
For $n\geq0$, the \emph{necklace functor} $\NecOp\colon\PSh(\Mol_n^+)\to\PSh(\Mol_n^+)$ is defined by
\[
  (\NecOp F)(T)=\colim_{(T\to B,\;N\to \yo B)\in\cJ(T)^{\op}}\Map_{\PSh(\Mol_n^+)}(N,F)
  \qquad\bigl(F\in\PSh(\Mol_n^+),\;T\in\Mol_n^+\bigr),
\]
using \lk{definition.8.3.5}{Definition\nobreakspace 8.3.5\null }.
When the ambient dimension $n$ needs emphasis, we write $\NecOp_n$ and $\Lseg_{\Mol_n^+}$ for the necklace functor and Segal reflector on $\PSh(\Mol_n^+)$, reserving $\Lseg_k$ for one-variable Segalification in coordinate~$k$.
\end{definition}

\begin{lemma}[Groupoid completion of a (co)cartesian fibration is the colimit of the completions of its fibres]
\label{lem:actnec-completion-of-fibrations}
Let $\cD$ be a small $\infty$-category, and let $\cX\to\cD$ be a cartesian fibration classified by $G\colon\cD^{\op}\to\CatInf$ \cite[{Theorem~3.2.0.1}]{Lur09}.
Then there is an equivalence in $\Spa$,
\[
  \abs{\cX}\xrightarrow{\ \simeq\ }\colim_{x\in\cD^{\op}}\abs{G(x)},
\]
natural in $\cX\in\mathrm{Cart}(\cD)$ (the subcategory of cartesian fibrations and cartesian-edge-preserving functors) and under base change along functors $\cD_1\to\cD_2$ of small $\infty$-categories.
Dually, for a cocartesian fibration $\cY\to\cD$ classified by $H\colon\cD\to\CatInf$, there is a natural equivalence $\abs{\cY}\xrightarrow{\simeq}\colim_{x\in\cD}\abs{H(x)}$.
\end{lemma}
\begin{proof}[prf:actnec-completion-of-fibrations]
We treat both cases at once.
Let $p\colon\cE\to\cD$ be the fibration, and put $I_\cD=\cD^{\op}$ and $E=G$ in the cartesian case and $I_\cD=\cD$ and $E=H$ in the cocartesian case.

\emph{Step~1: fibrations over varying bases.}
In a larger universe, let $\mathcal A$ be the $\infty$-category of these fibrations and of the commutative squares preserving cartesian (respectively cocartesian) edges.
A map $p'\to p$ in $\mathcal A$ over $f\colon\cD'\to\cD$ is a map $p'\to f^*p$ over $\cD'$ preserving these edges.
The equivalence of \cite[{Theorem~3.2.0.1}]{Lur09} between cartesian fibrations over $\cD$ and functors $\cD^{\op}\to\CatInf$ is natural in $\cD$, with pullback of fibrations corresponding to restriction of functors \cite[{Corollary~A.32}]{HGN17}; the cocartesian case follows by passing to opposites.
Hence $\mathcal A$ is equivalent to the $\infty$-category $\mathcal P$ of pairs $(\cD,E)$ with $E\colon I_\cD\to\CatInf$, where a map $(\cD',E')\to(\cD,E)$ over $f$ is a natural transformation from $E'$ to the restriction of $E$ along $I_f$.

\emph{Step~2: maps to a space.}
For every $K\in\Spa$,
\begin{equations*}[rL]
  \Map_{\Spa}(\abs{\cE},K)
  &\simeq\Map_{\CatInf}(\cE,K)
  \simeq\Map_{\mathcal A}(p,K\to\ast)
  \simeq\Map_{\mathcal P}\bigl((\cD,E),(\ast,K)\bigr)\\
  &\simeq\Map_{\Fun(I_\cD,\CatInf)}(E,\const K)
  \simeq\Map_{\Fun(I_\cD,\Spa)}(\abs{E},\const K)
  \simeq\Map_{\Spa}\Bigl(\colim_{I_\cD}\abs{E},K\Bigr).
\end{equations*}
The first and fifth equivalences are the adjunction of groupoid completion (\lk{section*.54}{Proposition\nobreakspace 1.1.24\null \nobreakspace\textup{{\textup  {(i)}}\null }}).
The second holds because every edge of $K$ is cartesian and cocartesian over $\ast$, and the third is Step~1.
The fourth holds because the cartesian lift of $\cD\to\ast$ in $\mathcal P$ with target $(\ast,K)$ has source $(\cD,\const K)$.

\emph{Step~3: naturality.}
All these equivalences are natural in $K$ and in $p\in\mathcal A$.
By the Yoneda lemma (\cite[{Theorem~8.3.3.13, \href{https://kerodon.net/tag/03NJ}{Tag\nobreakspace 03NJ}}]{Lur18}), $\abs{\cE}\simeq\colim_{I_\cD}\abs{E}$ naturally in $p\in\mathcal A$, that is, jointly in edge-preserving functors over a fixed base and under base change.
\end{proof}

\begin{lemma}[Finality for colimits of right fibrations]
\label{lem:actnec-rfib-colimit-finality}
Let $I$ and $D$ be small $\infty$-categories and let $q_\bullet\colon I\to(\CatInf)_{/D}$, $i\mapsto(q_i\colon D_i\to D)$, be a diagram of right fibrations classifying presheaves $H_i\in\PSh(D)$.
Then the functor $p\colon\int_{i\in I}D_i\to D$ induced by the $q_i$ from the cocartesian Grothendieck construction is final if and only if $\colim_{i\in I}H_i(d)\simeq\ast$ for every $d\in D$.
\end{lemma}
\begin{proof}[prf:actnec-rfib-colimit-finality]
Fix $d\in D$.
Base change along $D_{d/}\to D$ in each fibre of $\int_{i\in I}D_i\to I$ identifies $d/p\simeq\int_{i\in I}(d/q_i)$.
Because each $q_i\colon D_i\to D$ is a right fibration, taking the $q_i$-cartesian lift of $h\colon d\to q_i(x)$ defines a right adjoint $d/q_i\to H_i(d)$ to the fibre inclusion $H_i(d)\hookrightarrow d/q_i$, so $\abs{d/q_i}\simeq H_i(d)$ naturally in $i\in I$.
By \lk{lemma.8.3.7}{Lemma\nobreakspace 8.3.7\null }, $\abs{d/p}\simeq\colim_{i\in I}\abs{d/q_i}\simeq\colim_{i\in I}H_i(d)$, and \lk{proposition.A.1.3}{Proposition\nobreakspace A.1.3\null } gives the finality criterion.
\end{proof}

\begin{corollary}[Colimits over slices of a presheaf colimit]
\label{cor:actnec-slice-colimit-fubini}
Let $\cC$ be a small $\infty$-category, let $X\simeq\colim_{i\in I}X_i$ be a small colimit in $\PSh(\cC)$, and let $\Phi\colon\cC_{/X}\to\cE$ be a functor into a cocomplete $\infty$-category $\cE$.
Then $\int_{i\in I}\cC_{/X_i}\to\cC_{/X}$ is final, and
\[
  \colim_{\cC_{/X}}\Phi\;\simeq\;\colim_{i\in I}\colim_{\cC_{/X_i}}\bigl(\Phi|_{\cC_{/X_i}}\bigr).
\]
\end{corollary}
\begin{proof}[prf:actnec-slice-colimit-fubini]
Take $D=\cC_{/X}$ and $D_i=\cC_{/X_i}$ in \lk{lemma.8.3.8}{Lemma\nobreakspace 8.3.8\null }, so $H_i(c,x)=\fib_x(X_i(c)\to X(c))$.
Universality of colimits in $\Spa$ \cite[{Corollary~7.7.3.23, \href{https://kerodon.net/tag/05V5}{Tag\nobreakspace 05V5}}]{Lur18} gives $\colim_i H_i(c,x)\simeq\ast$, so $p\colon\int_i D_i\to D$ is final and $\colim_D\Phi\simeq\colim_{\int_i D_i}\Phi p$ \cite[{dual of Corollary~7.2.2.3, \href{https://kerodon.net/tag/02XR}{Tag\nobreakspace 02XR}}]{Lur18}.
For the projection $\pi\colon\int_i D_i\to I$, the inclusion $D_i\hookrightarrow\pi/i$ has left adjoint given by cocartesian transport into $D_i$, hence is final.
Pointwise left Kan extension of $\Phi p$ along $\pi$ therefore has value $\colim_{D_i}(\Phi|_{D_i})$ at $i$; taking its colimit over $I$ yields the displayed formula.
\end{proof}

\begin{hypothesis}[Presentation context]
\label{hyp:actnec-presentation-context}
Let $\operatorname{rep}\colon\cC\hookrightarrow\cN$ be a fully faithful functor between essentially small $\infty$-categories with left adjoint $\operatorname{tgt}\colon\cN\to\cC$ ($\operatorname{tgt}\circ\operatorname{rep}\simeq\id_\cC$), and let $\cL\hookrightarrow\PSh(\cC)$ be an accessible localization with reflector $L$.
Assume that for every $X\in\cN$, the presheaf map $\Map_\cN(\operatorname{rep}(-),X)\to\Map_\cC(-,\operatorname{tgt}(X))$ induced by the unit $X\to\operatorname{rep}(\operatorname{tgt}(X))$ is an $\cL$-equivalence, and set $Q:=\operatorname{tgt}_!\operatorname{rep}_*\colon\PSh(\cC)\to\PSh(\cC)$.
\end{hypothesis}

\begin{lemma}[Calculus of presentation contexts]
\label{lem:actnec-presentation-context-calculus}
Assume \lk{hypothesis.8.3.10}{Hypothesis\nobreakspace 8.3.10\null }.
Then:
\begin{enumerate}[label=\textup{(\roman*)}]
  \item\ilb{item:actnec-presentation-context-calculus-formula}
    For every $F\in\PSh(\cC)$ and every $T\in\cC$, there is a natural equivalence in $\Spa$,
    \[
      (QF)(T)\;\simeq\;\colim_{(T\to\operatorname{tgt}(X),\,X)\in(\cN\times_\cC\cC_{T/})^{\op}}(\operatorname{rep}_*F)(X).
    \]
  \item\ilb{item:actnec-presentation-context-calculus-unit}
    Under the counit equivalence $\operatorname{rep}^*\operatorname{rep}_*\xrightarrow{\simeq}\id_{\PSh(\cC)}$ and the identity $\operatorname{rep}^*\operatorname{tgt}^*\simeq\id_{\PSh(\cC)}$, the adjunction unit $\alpha\colon\id_{\PSh(\cN)}\Rightarrow\operatorname{tgt}^*\operatorname{tgt}_!$ induces at $\operatorname{rep}_*F$ a natural transformation $\eta_F\colon F\to QF$ that is an $\cL$-equivalence for every $F\in\PSh(\cC)$.
  \item\ilb{item:actnec-presentation-context-calculus-comparison}
    The unit $\eta$ induces a natural $\cL$-equivalence $\lambda_F\colon QF\to LF$ under $F$ (compatible with the localization unit $\ell_F\colon F\to LF$), which is an equivalence if and only if $QF\in\cL$.
\end{enumerate}
\end{lemma}
\begin{proof}[prf:actnec-presentation-context-calculus]
\emph{Assertion~\lk{section*.886}{\textup{{\textup  {(i)}}\null }}.}
The functor $\operatorname{tgt}_!\colon\PSh(\cN)\to\PSh(\cC)$ is left Kan extension along $\operatorname{tgt}^{\op}\colon\cN^{\op}\to\cC^{\op}$.
By \cite[{Corollary~7.3.2.14, \href{https://kerodon.net/tag/03U3}{Tag\nobreakspace 03U3}}]{Lur18}, factor $\operatorname{tgt}^{\op}$ through its mapping cylinder, apply the pointwise formula \cite[{Proposition~7.3.5.1, \href{https://kerodon.net/tag/0300}{Tag\nobreakspace 0300}}]{Lur18} to the full inclusion of $\cN^{\op}$, and restrict the extension to $\cC^{\op}$.
In the cylinder, the mapping space from $X\in\cN^{\op}$ to $T\in\cC^{\op}$ is $\Map_{\cC^{\op}}(\operatorname{tgt}^{\op}X,T)$.
Hence, for every $G\in\PSh(\cN)$ and $T\in\cC$,
\[
  (\operatorname{tgt}_!G)(T)
  \;\simeq\;\colim_{\cN^{\op}\times_{\cC^{\op}}(\cC^{\op})_{/T}}G
  \;\simeq\;\colim_{(\cN\times_\cC\cC_{T/})^{\op}}G.
\]
The last equivalence uses $(\cC^{\op})_{/T}\simeq(\cC_{T/})^{\op}$.
Setting $G=\operatorname{rep}_*F$ yields the displayed formula.

\emph{Assertion~\lk{section*.887}{\textup{{\textup  {(ii)}}\null }}.}
Since $\operatorname{rep}\colon\cC\hookrightarrow\cN$ is fully faithful, right Kan extension $\operatorname{rep}_*\colon\PSh(\cC)\to\PSh(\cN)$ along $\operatorname{rep}^{\op}$ is fully faithful (the duals of \cite[{Corollary~7.3.6.15, \href{https://kerodon.net/tag/030S}{Tag\nobreakspace 030S}}]{Lur18} and \cite[{Corollary~7.3.6.3, \href{https://kerodon.net/tag/030B}{Tag\nobreakspace 030B}}]{Lur18}), so the counit $\operatorname{rep}^*\operatorname{rep}_*\xrightarrow{\simeq}\id_{\PSh(\cC)}$ is an equivalence.
Likewise, $\operatorname{tgt}\circ\operatorname{rep}\simeq\id_\cC$ yields a canonical equivalence $\operatorname{rep}^*\operatorname{tgt}^*\simeq\id_{\PSh(\cC)}$.
Whiskering the unit $\alpha\colon\id_{\PSh(\cN)}\Rightarrow\operatorname{tgt}^*\operatorname{tgt}_!$ of $\operatorname{tgt}_!\dashv\operatorname{tgt}^*$ with $\operatorname{rep}^*$ gives a natural transformation
\[
  \tau\colon\operatorname{rep}^*
  \xrightarrow{\ \operatorname{rep}^*\alpha\ }
  \operatorname{rep}^*\operatorname{tgt}^*\operatorname{tgt}_!
  \;\simeq\;
  \operatorname{tgt}_!
\]
in $\Fun(\PSh(\cN),\PSh(\cC))$, whose composite with $\operatorname{rep}_*$ and the inverse counit equivalence $\id_{\PSh(\cC)}\xrightarrow{\simeq}\operatorname{rep}^*\operatorname{rep}_*$ is $\eta\colon\id_{\PSh(\cC)}\Rightarrow Q$.

Both $\operatorname{rep}^*$ (left adjoint to $\operatorname{rep}_*$) and $\operatorname{tgt}_!$ (left adjoint to $\operatorname{tgt}^*$) preserve all small colimits \cite[{Corollary~7.1.4.28, \href{https://kerodon.net/tag/02KE}{Tag\nobreakspace 02KE}}]{Lur18}.
Moreover, since the reflector $L\colon\PSh(\cC)\to\cL$ is a left adjoint and equivalences in $\cL$ are closed under small colimits, the full subcategory of $\PSh(\cN)$ spanned by those $G$ for which $\tau_G\colon\operatorname{rep}^*G\to\operatorname{tgt}_!G$ is an $\cL$-equivalence is closed under all small colimits in $\PSh(\cN)$.
On a representable presheaf $\yo_\cN(X)\in\PSh(\cN)$ ($X\in\cN$), we have $\operatorname{tgt}_!(\yo_\cN(X))\simeq \yo_\cC(\operatorname{tgt}(X))$, and the adjunction $\operatorname{tgt}_!\dashv\operatorname{tgt}^*$ identifies $\alpha_{\yo_\cN(X)}\colon \yo_\cN(X)\to\operatorname{tgt}^*\yo_\cC(\operatorname{tgt}(X))$ at $Y\in\cN$ with
\[
  \Map_\cN(Y,X)\longrightarrow\Map_\cC\bigl(\operatorname{tgt}(Y),\operatorname{tgt}(X)\bigr)\;\simeq\;\Map_\cN\bigl(Y,\operatorname{rep}(\operatorname{tgt}(X))\bigr)
\]
(sending $\id_X$ at $Y=X$ to $\id_{\operatorname{tgt}(X)}$, hence induced by postcomposition with the unit $u_X\colon X\to\operatorname{rep}(\operatorname{tgt}(X))$ of $\operatorname{tgt}\dashv\operatorname{rep}$).
Restricting along $Y=\operatorname{rep}(T)$ identifies $\tau_{\yo_\cN(X)}$ with the presheaf map $\Map_\cN(\operatorname{rep}(-),X)\to\Map_\cC(-,\operatorname{tgt}(X))$ induced by $u_X$, which is an $\cL$-equivalence by \lk{hypothesis.8.3.10}{Hypothesis\nobreakspace 8.3.10\null }.
Because $\PSh(\cN)$ is generated under small colimits by representables (\cite[{Theorem~8.4.2.1, \href{https://kerodon.net/tag/03W2}{Tag\nobreakspace 03W2}}]{Lur18}, \cite[{Definition~8.4.1.15, \href{https://kerodon.net/tag/03VP}{Tag\nobreakspace 03VP}}]{Lur18}), $\tau_G$ is an $\cL$-equivalence for every $G\in\PSh(\cN)$.
Evaluating at $G=\operatorname{rep}_*F$ shows that $\eta_F\colon F\to QF$ is an $\cL$-equivalence.

\emph{Assertion~\lk{section*.888}{\textup{{\textup  {(iii)}}\null }}.}
Let $\ell\colon\id_{\PSh(\cC)}\Rightarrow L$ be the localization unit of $\cL\hookrightarrow\PSh(\cC)$.
By~\lk{section*.887}{\textup{{\textup  {(ii)}}\null }}, $L(\eta_F)\colon LF\xrightarrow{\simeq}L(QF)$ is a natural equivalence for every $F\in\PSh(\cC)$.
Naturality of $\ell$ gives a commutative square $\ell_{QF}\circ\eta_F\simeq L(\eta_F)\circ\ell_F$, so setting $\lambda_F:=L(\eta_F)^{-1}\circ\ell_{QF}\colon QF\to LF$ defines a natural transformation satisfying $\lambda_F\circ\eta_F\simeq\ell_F$.
The inverse $L(\eta_F)^{-1}$ is an equivalence and $\ell_{QF}$ is an $\cL$-equivalence, so $\lambda_F$ is an $\cL$-equivalence.
It is an equivalence if and only if $\ell_{QF}$ is an equivalence.
This is equivalent to $QF\in\cL$.
\end{proof}

\begin{lemma}[Active morphisms out of a binary composite]
\label{lem:actnec-active-composites}
Let $n\geq0$.
\begin{enumerate}[label=\textup{(\roman*)}]
  \item\ilb{item:actnec-active-composites-cocone}
  Let $A=A_2\circ_kA_1$ be a binary composite of $n$-molecules along $R\in\Mol_k$ ($0\leq k<n$), put $A_0=J_k^nR$ (\lk{definition.8.2.38}{Definition\nobreakspace 8.2.38\null }), and let $u_i\colon A_i\inertto A$ ($i=0,1,2$) be the legs of its binary composite cocone (\lk{construction.7.4.1}{Construction\nobreakspace 7.4.1\null }).
  Let $f\colon A\actto B$ be active in $\Mol_n^+$, with active--inert factorizations
  \[
    f\circ u_i\simeq v_i\circ f_i,
    \qquad
    A_i\xactto[f_i]B_i\xinertto[v_i]B.
  \]
  Then the $v_i$ are the legs of the binary composite cocone of a composite $B\simeq B_2\circ_kB_1$.
  \item\ilb{item:actnec-active-composites-colimit}
  In~\lk{section*.890}{\textup{{\textup  {(i)}}\null }}, let $\Psi\colon(\Mol_n^+)^{\Inert}_{/B}\to\cE$ be a functor into a cocomplete $\infty$-category, and write $f\lambda\inertto B$ and $f_i\lambda\inertto B_i$ for the inert images of atoms $\lambda$ (\lk{definition.8.3.3}{Definition\nobreakspace 8.3.3\null }).
  Then the legs $u_i$ induce an equivalence
  \[
    \colim_{\lambda\in(\Atom_n)_{/\Gen(A)}}\Psi(f\lambda)\;\simeq\;C_2\mathop{\amalg}_{C_0}C_1,
    \qquad
    C_i=\colim_{\lambda\in(\Atom_n)_{/\Gen(A_i)}}\Psi(v_i\circ f_i\lambda).
  \]
  \item\ilb{item:actnec-active-composites-induction}
  Let $\mathcal P$ be a class of active morphisms of $\Mol_n^+$ that is closed under equivalences and contains every active morphism with atomic source.
  If $f\in\mathcal P$ whenever $f_0,f_1,f_2\in\mathcal P$ in~\lk{section*.890}{\textup{{\textup  {(i)}}\null }}, then $\mathcal P$ contains every active morphism of $\Mol_n^+$.
\end{enumerate}
\end{lemma}
\begin{proof}[prf:actnec-active-composites]
\emph{Assertion~\lk{section*.890}{\textup{{\textup  {(i)}}\null }}.}
Let $D$ be the inert span $c_n\leftarrowtail c_k\inertto c_n$ over $W=c_n\amalg_{c_k}c_n$, and let $h\colon W\actto A$ be the active morphism of \lk{construction.7.4.1}{Construction\nobreakspace 7.4.1\null }, so that $u_\bullet=\im_A(h\circ D)$.
Precomposition with an active morphism changes only the active factor of a factorization, so $\im_B$ inverts active morphisms (\lk{lemma.1.3.3}{Lemma\nobreakspace 1.3.3\null }).
Applied to the active units $h\circ D\to u_\bullet$, this gives equivalences of inert spans over $B$
\[
  v_\bullet=\im_B(f\circ u_\bullet)\simeq\im_B(f\circ h\circ D).
\]
The composite $f\circ h$ is a morphism of $\Mol_n$ (\lk{theorem.7.1.41}{Theorem\nobreakspace 7.1.41\null }), so its realization is an object of $\Mol(W)$ whose restriction along $\nabla_{k,n}$ is $B$.
By \lk{section*.277}{Theorem\nobreakspace 3.2.3\null \nobreakspace\textup{{\textup  {(iii)}}\null }}, it is the functor $W\to B_2\circ_kB_1\simeq B$ induced by the marks of a composable pair.
Hence $\im_B(f\circ h\circ D)$ is the binary composite cocone of $B_2\circ_kB_1$.

\emph{Assertion~\lk{section*.891}{\textup{{\textup  {(ii)}}\null }}.}
By \lk{section*.277}{Theorem\nobreakspace 3.2.3\null \nobreakspace\textup{{\textup  {(iii)}}\null }} and \lk{theorem.3.3.12}{Theorem\nobreakspace 3.3.12\null }, the legs $u_i$ induce an equivalence $\Gen(A)\simeq\Gen(A_2)\amalg_{\Gen(A_0)}\Gen(A_1)$ in $\PSh(\Atom_n)$.
For every atom $\lambda\inertto A_i$, the morphism $f\circ u_i\circ\lambda\simeq v_i\circ f_i\circ\lambda$ has inert image $v_i\circ f_i\lambda$, because $v_i$ is inert.
These identifications are natural in $\lambda$ and $i$ (\lk{corollary.7.2.40}{Corollary\nobreakspace 7.2.40\null }, \lk{lemma.1.3.3}{Lemma\nobreakspace 1.3.3\null }).
Applying \lk{corollary.8.3.9}{Corollary\nobreakspace 8.3.9\null } to the pushout and the functor $\lambda\mapsto\Psi(f\lambda)$ proves the claim.

\emph{Assertion~\lk{section*.892}{\textup{{\textup  {(iii)}}\null }}.}
We prove by induction on $0\leq m\leq n$ that $\mathcal P$ contains every active morphism with source $J_m^nT$, $T\in\Mol_m$.
The case $m=n$ is the assertion.
For $m=0$, every $T\in\Mol_0$ is an atom (\lk{lemma.3.1.18}{Lemma\nobreakspace 3.1.18\null }, \lk{definition.3.3.1}{Definition\nobreakspace 3.3.1\null }), and so is $J_0^nT$ (\lk{convention.7.2.37}{Convention\nobreakspace 7.2.37\null }).
Let $m\geq1$.
By \lk{theorem.3.3.7}{Theorem\nobreakspace 3.3.7\null }, it suffices to treat the following three cases.
\begin{enumerate}[label=\textup{(\alph*)}]
  \item
  If $T=\walkingid^*T'$ with $T'\in\Mol_{m-1}$, then $J_m^nT\simeq J_{m-1}^nT'$ (\lk{section*.878}{Proposition\nobreakspace 8.2.36\null \nobreakspace\textup{{\textup  {(ii)}}\null }}), and the induction hypothesis applies.
  \item
  If $T$ is an $m$-atom, then $J_m^nT$ is an atom of $\Mol_n^+$ (\lk{convention.7.2.37}{Convention\nobreakspace 7.2.37\null }).
  \item
  Let $T=T_2\circ_kT_1$ along $R\in\Mol_k$ ($0\leq k<m$), and assume the claim for $T_1$ and $T_2$.
  Since $n-m<n-k$, \lk{section*.68}{Proposition\nobreakspace 1.1.28\null \nobreakspace\textup{{\textup  {(iii)}}\null }\nobreakspace\textup{{\textup  {(f)}}\null }} identifies the marks in $J_m^nT\simeq J_m^nT_2\circ_kJ_m^nT_1$.
  For an active morphism $f$ out of this composite, the sources of $f_1$, $f_2$ and $f_0$ are $J_m^nT_1$, $J_m^nT_2$ and $J_k^nR$.
  Hence $f_1,f_2\in\mathcal P$ by assumption and $f_0\in\mathcal P$ by the induction hypothesis, so $f\in\mathcal P$.
\end{enumerate}
\end{proof}

\begin{proposition}[Necklace augmentations generate the Segal condition]
\label{prop:actnec-necklaces-segal-equivalences}
Let $n\geq0$, with $\cN_n$ as in \lk{definition.8.3.4}{Definition\nobreakspace 8.3.4\null }.
For every active morphism $f\colon A\actto B$ of $\Mol_n^+$, the necklace $N_f$ is a finite colimit of representables in $\PSh(\Mol_n^+)$, hence compact, and the augmentation $\nu_f\colon N_f\to \yo B$ is a $\Seg(\Mol_n^+)$-equivalence (\lk{definition.7.4.2}{Definition\nobreakspace 7.4.2\null }).
Conversely, every binary composite core $\yo P_2\amalg_{\yo R}\yo P_1\to \yo(P_2\circ_k P_1)$ is a necklace augmentation, so a presheaf $G\in\PSh(\Mol_n^+)$ belongs to $\Seg(\Mol_n^+)$ if and only if $\nu^*\colon G(B)\to\Map_{\PSh(\Mol_n^+)}(N,G)$ is an equivalence for every $(N,B,\nu)\in\cN_n$.
\end{proposition}
\begin{proof}[prf:actnec-necklaces-segal-equivalences]
\emph{Step~1: $N_f$ is a finite colimit of representables and $\nu_f$ is a $\Seg(\Mol_n^+)$-equivalence.}
We use the induction of \lk{section*.892}{Lemma\nobreakspace 8.3.12\null \nobreakspace\textup{{\textup  {(iii)}}\null }}.

If $A$ is an atom, then $\id_A$ is terminal in $(\Atom_n)_{/\Gen(A)}$ and $f\circ\id_A$ has inert image $\id_B$, so $\nu_f\colon N_f\to\yo B$ is an equivalence.

Let $A=A_2\circ_kA_1$ with $f_i\colon A_i\actto B_i$ as in \lk{section*.890}{Lemma\nobreakspace 8.3.12\null \nobreakspace\textup{{\textup  {(i)}}\null }}, and assume the claim for $f_0$, $f_1$ and $f_2$.
Applying \lk{section*.891}{Lemma\nobreakspace 8.3.12\null \nobreakspace\textup{{\textup  {(ii)}}\null }} to $\Psi=\yo$ with values in $\PSh(\Mol_n^+)_{/\yo B}$ factors $\nu_f$ as
\[
  N_f\simeq N_{f_2}\mathop{\amalg}_{N_{f_0}}N_{f_1}
  \longrightarrow\yo B_2\mathop{\amalg}_{\yo B_0}\yo B_1
  \longrightarrow\yo B.
\]
Thus $N_f$ is a finite colimit of representables.
The first map is a pushout of $\Seg(\Mol_n^+)$-equivalences.
The second is a $\Seg(\Mol_n^+)$-equivalence by \lk{definition.7.4.2}{Definition\nobreakspace 7.4.2\null }, because $\yo B_i\to\yo B$ are the legs of a binary composite cocone (\lk{section*.890}{Lemma\nobreakspace 8.3.12\null \nobreakspace\textup{{\textup  {(i)}}\null }}).

Since finite colimits of representables are compact in $\PSh(\Mol_n^+)$ \cite[{Corollary~9.2.5.25, \href{https://kerodon.net/tag/064X}{Tag\nobreakspace 064X}}]{Lur18}, every $N_f$ is compact.

\emph{Step~2: every binary composite core is a necklace augmentation.}
Let $P=P_2\circ_kP_1$ be a binary composite of $n$-molecules along $R$ ($0\leq k<n$), and let $h\colon c_n\circ_kc_n\actto P$ be the active morphism given by the marks (\lk{construction.7.4.1}{Construction\nobreakspace 7.4.1\null }).
The binary composite cocone of $c_n\circ_kc_n$ consists of the atoms $c_n\leftarrowtail c_k\inertto c_n$, and its inert images under $h$ are $P_1\leftarrowtail J_k^nR\inertto P_2$ by the construction of the cocone of $P$.
By Step~1, the necklaces of the active morphisms $c_n\actto P_1$, $c_k\actto J_k^nR$ and $c_n\actto P_2$ are representable, so the displayed factorization identifies $\nu_h$ with $\yo P_2\amalg_{\yo R}\yo P_1\to\yo P$.

Hence a presheaf that satisfies the condition for every necklace is Segal (\lk{definition.7.4.2}{Definition\nobreakspace 7.4.2\null }), and the converse is Step~1.
The augmentations $\id\colon\yo B\to\yo B$ in $\cN_n$ impose no condition.
\end{proof}

\begin{proposition}[The necklace functor is $\operatorname{tgt}_!\operatorname{rep}_*$]
\label{prop:actnec-necklace-functor-formula}
Let $n\geq0$, with $\cN_n$, $\operatorname{tgt}$, $\operatorname{rep}$, and $\NecOp$ as in \lk{definition.8.3.4}{Definition\nobreakspace 8.3.4\null }--\lk{definition.8.3.6}{Definition\nobreakspace 8.3.6\null }.
Then $\cN_n$ is essentially small, $\operatorname{rep}\colon\Mol_n^+\hookrightarrow\cN_n$ is fully faithful with left adjoint $\operatorname{tgt}\colon\cN_n\to\Mol_n^+$ satisfying $\operatorname{tgt}\circ\operatorname{rep}\simeq\id$, and $\NecOp\simeq\operatorname{tgt}_!\operatorname{rep}_*$ preserves filtered colimits.
Moreover, there is a natural $\Seg(\Mol_n^+)$-equivalence $\eta\colon\id\to\NecOp$, and for every $F\in\PSh(\Mol_n^+)$ a natural $\Seg(\Mol_n^+)$-equivalence $\NecOp F\to\Lseg F$ under $F$, which is an equivalence if and only if $\NecOp F\in\Seg(\Mol_n^+)$.
\end{proposition}
\begin{proof}[prf:actnec-necklace-functor-formula]
Because $\Mol_n^+$ is essentially small (\lk{corollary.3.1.17}{Corollary\nobreakspace 3.1.17\null }, \lk{theorem.7.1.41}{Theorem\nobreakspace 7.1.41\null }, \lk{convention.7.1.47}{Convention\nobreakspace 7.1.47\null }), $\cN_n$ is essentially small.
For every active $f\colon A\actto B$, $\Map_{\PSh(\Mol_n^+)}(N_f,F)\simeq\lim_{\lambda\in(\Atom_n)_{/\Gen(A)}^{\op}}F(f\lambda)$, and when $f=\id_A$ on an atom $A$, $N_{\id_A}\simeq \yo A$.
By \lk{lemma.8.3.2}{Lemma\nobreakspace 8.3.2\null },
\[
  \Map_{\cN_n}(\operatorname{rep} T,\operatorname{rep} T')\simeq\Map_{\Mol_n^+}(T,T'),
  \qquad
  \Map_{\cN_n}\bigl((N,B,\nu),\operatorname{rep} T\bigr)\simeq\Map_{\Mol_n^+}(B,T),
\]
and $\Map_{\cN_n}(\operatorname{rep} T,(N,B,\nu))\simeq N(T)$.
Thus $\operatorname{rep}$ is fully faithful with left adjoint $\operatorname{tgt}\dashv\operatorname{rep}$ ($\operatorname{tgt}\circ\operatorname{rep}\simeq\id$), and $(\operatorname{rep}_*F)(N,B,\nu)\simeq\Map_{\PSh(\Mol_n^+)}(N,F)$.
For each $(N,B,\nu)\in\cN_n$, the unit $\nu\colon N\to \yo B$ is a $\Seg(\Mol_n^+)$-equivalence (\lk{proposition.8.3.13}{Proposition\nobreakspace 8.3.13\null }).
Thus we have the presentation context of \lk{hypothesis.8.3.10}{Hypothesis\nobreakspace 8.3.10\null } with $\cL=\Seg(\Mol_n^+)$.
The formula of \lk{section*.886}{Lemma\nobreakspace 8.3.11\null \nobreakspace\textup{{\textup  {(i)}}\null }} identifies $\NecOp\simeq\operatorname{tgt}_!\operatorname{rep}_*$.
The unit and comparison are the $\Seg(\Mol_n^+)$-equivalences of \lk{section*.887}{Lemma\nobreakspace 8.3.11\null \nobreakspace\textup{{\textup  {(ii)}}\null }} and \lk{section*.888}{Lemma\nobreakspace 8.3.11\null \nobreakspace\textup{{\textup  {(iii)}}\null }}.
Compactness of every $N$ (\lk{proposition.8.3.13}{Proposition\nobreakspace 8.3.13\null }) implies that $\operatorname{rep}_*$ and $\NecOp$ preserve filtered colimits.
\end{proof}

\begin{theorem}[Segalification is the colimit of iterated necklace functors]
\label{thm:actnec-sequential-segalification}
Let $n\geq0$, with $\NecOp$ and $\eta\colon\id\to\NecOp$ as in \lk{proposition.8.3.14}{Proposition\nobreakspace 8.3.14\null }.
Then:
\begin{enumerate}[label=\textup{(\roman*)}]
  \item\ilb{item:actnec-sequential-segalification-commute}
  There is a natural homotopy $\NecOp\eta\simeq\eta\NecOp\colon\NecOp\to\NecOp^2$.
  \item\ilb{item:actnec-sequential-segalification-fixed}
  For $F\in\PSh(\Mol_n^+)$, the unit $\eta_F\colon F\to\NecOp F$ is an equivalence if and only if $F\in\Seg(\Mol_n^+)$.
  \item\ilb{item:actnec-sequential-segalification-colimit}
  For every $F\in\PSh(\Mol_n^+)$, there is a natural equivalence
  \[
    \Lseg F\;\simeq\;\colim\Bigl(F\xrightarrow{\eta_F}\NecOp F\xrightarrow{\eta_{\NecOp F}}\NecOp^2 F\longrightarrow\cdots\Bigr).
  \]
\end{enumerate}
\end{theorem}
\begin{proof}[prf:actnec-sequential-segalification]
From $\operatorname{tgt}\dashv\operatorname{rep}$ ($\operatorname{tgt}\circ\operatorname{rep}\simeq\id$, \lk{proposition.8.3.14}{Proposition\nobreakspace 8.3.14\null }) we obtain the adjoint quadruple
\[
  \dg{107}{183.42657pt}{32.56726pt}{26.25528pt}
\]
with unit $u\colon\id\to\operatorname{tgt}^*\operatorname{tgt}_!$, invertible counit $\epsilon\colon\operatorname{tgt}_!\operatorname{tgt}^*\xrightarrow{\simeq}\id$, and comparison $\alpha_X\colon\operatorname{tgt}^*X\to\operatorname{rep}_*X$ adjoint to $\operatorname{rep}^*\operatorname{tgt}^*X\xrightarrow{\simeq}X$.
Then $\eta_F=\operatorname{rep}^*(u_{\operatorname{rep}_*F})$, and the component of $\alpha_X$ at $(N,B,\nu)$ is $\nu^*$.
These maps fit into the commutative diagrams
\begin{equation}\label{eq:actnec-sequential-unit-factorizations}
  \dg{108}{118.2124pt}{27.50462pt}{25.74915pt}
  \qquad\qquad
  \dg{109}{119.82518pt}{25.87901pt}{25.59576pt}
\end{equation}
In the left triangle, both maps have adjunct $\eta_X$ under $\operatorname{rep}^*\dashv\operatorname{rep}_*$.
In the right triangle, naturality of $u$ at $\alpha_X$ gives $u_{\operatorname{rep}_*X}\circ\alpha_X\simeq\operatorname{tgt}^*(\operatorname{tgt}_!(\alpha_X)\circ\epsilon_X^{-1})$, and applying $\operatorname{rep}^*$ identifies $\operatorname{tgt}_!(\alpha_X)\circ\epsilon_X^{-1}\simeq\eta_X$.

\emph{Assertion~\lk{section*.896}{\textup{{\textup  {(i)}}\null }}.}
Naturality of $u$ and~\lk{equation.8.1}{Equation\nobreakspace 8.1\null } give
\[
  \operatorname{tgt}^*(\NecOp\eta_F)\circ u_{\operatorname{rep}_*F}
  \simeq u_{\operatorname{rep}_*\NecOp F}\circ\operatorname{rep}_*(\eta_F)
  \simeq u_{\operatorname{rep}_*\NecOp F}\circ\alpha_{\NecOp F}\circ u_{\operatorname{rep}_*F}
  \simeq\operatorname{tgt}^*(\eta_{\NecOp F})\circ u_{\operatorname{rep}_*F},
\]
naturally in $F$.
Since $u$ is the unit of $\operatorname{tgt}_!\dashv\operatorname{tgt}^*$, taking adjuncts gives $\NecOp\eta_F\simeq\eta_{\NecOp F}$.

\emph{Assertion~\lk{section*.897}{\textup{{\textup  {(ii)}}\null }}.}
By \lk{proposition.8.3.13}{Proposition\nobreakspace 8.3.13\null }, $\alpha_F$ is an equivalence if and only if $F\in\Seg(\Mol_n^+)$.
If $\eta_F$ is an equivalence, then so are $\alpha_{\NecOp F}\circ u_{\operatorname{rep}_*F}$ and $u_{\operatorname{rep}_*F}\circ\alpha_F$ by~\lk{equation.8.1}{Equation\nobreakspace 8.1\null }.
Hence $u_{\operatorname{rep}_*F}$ has a left and a right inverse, so $u_{\operatorname{rep}_*F}$ and $\alpha_F$ are equivalences.
Conversely, if $\alpha_F$ is an equivalence, then $\operatorname{rep}_*F$ lies in the essential image of the fully faithful functor $\operatorname{tgt}^*$, on which $u$ is invertible.
Hence $\eta_F=\operatorname{rep}^*(u_{\operatorname{rep}_*F})$ is an equivalence.

\emph{Assertion~\lk{section*.898}{\textup{{\textup  {(iii)}}\null }}.}
Put $F_m=\NecOp^mF$ and $F_\infty=\colim_{m\geq0}F_m$ along the maps $\eta_{F_m}$.
Consider the sequence
\[
  \operatorname{rep}_*F_0\xrightarrow{\,u\,}\operatorname{tgt}^*F_1
  \xrightarrow{\,\alpha\,}\operatorname{rep}_*F_1
  \xrightarrow{\,u\,}\operatorname{tgt}^*F_2
  \xrightarrow{\,\alpha\,}\operatorname{rep}_*F_2
  \longrightarrow\cdots
\]
in $\PSh(\cN_n)$.
By~\lk{equation.8.1}{Equation\nobreakspace 8.1\null }, its terms $\operatorname{rep}_*F_m$ form the sequence with transition maps $\operatorname{rep}_*(\eta_{F_m})$.
The functor $\operatorname{rep}_*$ preserves filtered colimits, because $(\operatorname{rep}_*X)(N,B,\nu)\simeq\Map(N,X)$ and $N$ is compact (\lk{proposition.8.3.13}{Proposition\nobreakspace 8.3.13\null }).
Thus the sequence has colimit $\operatorname{rep}_*F_\infty$.
Its terms $\operatorname{tgt}^*F_m$ are cofinal, and the essential image of $\operatorname{tgt}^*$ is closed under colimits, because $\operatorname{tgt}^*$ is fully faithful and preserves colimits.
Hence $\operatorname{rep}_*F_\infty$ lies in this essential image, so $u_{\operatorname{rep}_*F_\infty}$ and $\eta_{F_\infty}=\operatorname{rep}^*(u_{\operatorname{rep}_*F_\infty})$ are equivalences.
By~\lk{section*.897}{\textup{{\textup  {(ii)}}\null }}, $F_\infty\in\Seg(\Mol_n^+)$.
Since each $\eta_{F_m}$ is a $\Seg(\Mol_n^+)$-equivalence (\lk{proposition.8.3.14}{Proposition\nobreakspace 8.3.14\null }), so is $F\to F_\infty$ (\cite[{Theorem~9.5.7.1, \href{https://kerodon.net/tag/06VH}{Tag\nobreakspace 06VH}}]{Lur18}, \cite[{Proposition~9.6.9.23, \href{https://kerodon.net/tag/06XQ}{Tag\nobreakspace 06XQ}}]{Lur18}, \cite[{Corollary~9.6.9.25, \href{https://kerodon.net/tag/06XS}{Tag\nobreakspace 06XS}}]{Lur18}).
Hence $F_\infty\simeq\Lseg F$, naturally in $F$.
\end{proof}

\begin{definition}[Active-cartesian augmentations and generalized presentations]
\label{def:actnec-generalized-presentations}
Let $n\geq0$, and let $\nu\colon W\to \yo B$ be an object of $\mathsf{Aug}(\Mol_n^+)$ (\lk{construction.8.3.1}{Construction\nobreakspace 8.3.1\null }).
\begin{enumerate}[label=\textup{(\arabic*)}]
  \item\ilb{item:actnec-generalized-presentations-active-cartesian-augmentations}
  We say $\nu\colon W\to \yo B$ is \emph{active-cartesian} if for every active morphism $a\colon U\actto V$ of $\Mol_n^+$, the naturality square
  \[
    \dg{110}{187.86829pt}{31.08722pt}{30.0401pt}
  \]
  is cartesian in $\Spa$.
  \item\ilb{item:actnec-generalized-presentations-contractible-atomic-fibres}
  We say $\nu\colon W\to \yo B$ is a \emph{generalized presentation} if $\nu$ is active-cartesian and, for every atom $A\in\Atom_n$ and every inert occurrence $j\colon A\inertto B$, the fibre $\fib_j(W(A)\to\Map_{\Mol_n^+}(A,B))$ is contractible.
\end{enumerate}
Let $\cG_n\hookrightarrow\mathsf{Aug}(\Mol_n^+)$ be the full subcategory spanned by all generalized presentations $(W,B,\nu)$ whose underlying presheaf $W$ is a small colimit of representables.
\end{definition}

\begin{definition}[Generalized probes]
\label{def:actnec-generalized-probes}
For $n\geq0$, an essentially small full subcategory $\cG_n^0\hookrightarrow\cG_n$ containing $\cN_n$ (\lk{definition.8.3.4}{Definition\nobreakspace 8.3.4\null }, \lk{definition.8.3.16}{Definition\nobreakspace 8.3.16\null }), and $T\in\Mol_n^+$, define the \emph{generalized probe} and \emph{generalized active-probe} categories by
\[
  \cJ_{\cG_n^0}(T)=\cG_n^0\mathop{\times}_{\Mol_n^+}(\Mol_n^+)_{T/},
  \qquad
  \cJ_{\cG_n^0}^{\Act}(T)=\cG_n^0\mathop{\times}_{\Mol_n^+}(\Mol_n^+)_{T/}^{\Act}.
\]
\end{definition}

\begin{lemma}[Active-cartesian augmentations are colimits of inert representables]
\label{lem:actnec-active-cartesian-inert-colimits}
Let $n\geq0$.
An augmentation $\nu\colon W\to \yo B$ in $\mathsf{Aug}(\Mol_n^+)$ (\lk{definition.8.3.16}{Definition\nobreakspace 8.3.16\null }) is active-cartesian if and only if $W\simeq\colim_{z\in I}\yo E_z$ over $\yo B$ for a small diagram $I\to(\Mol_n^+)^{\Inert}_{/B}$ of inert morphisms $v_z\colon E_z\inertto B$.
In this case one may take the projection
\[
  (\Mol_n^+)_{/W}\mathop{\times}_{(\Mol_n^+)_{/B}}(\Mol_n^+)^{\Inert}_{/B}\longrightarrow(\Mol_n^+)^{\Inert}_{/B},
\]
whose source consists of the elements $x\in W(E)$ with $\nu(x)\colon E\inertto B$ inert.
\end{lemma}
\begin{proof}[prf:actnec-active-cartesian-inert-colimits]
Under the slice equivalence $\PSh(\Mol_n^+)_{/\yo B}\simeq\PSh((\Mol_n^+)_{/B})$ \cite[{Corollary~8.4.9.6, \href{https://kerodon.net/tag/04BW}{Tag\nobreakspace 04BW}}]{Lur18}, an augmentation corresponds to the presheaf of its fibres.
Let $r\dashv\operatorname{incl}$ be the inert-image reflection of \lk{lemma.1.3.3}{Lemma\nobreakspace 1.3.3\null }, where $\operatorname{incl}\colon(\Mol_n^+)^{\Inert}_{/B}\hookrightarrow(\Mol_n^+)_{/B}$ is the inclusion.
An active triangle in $(\Mol_n^+)_{/B}$ has equivalent inert images by uniqueness of factorization, and each unit $u\to\operatorname{incl}(r(u))$ is active.
Thus the fibre presheaf sends active triangles to equivalences if and only if it is pulled back along $r$ from its restriction along $\operatorname{incl}$.
Since $\operatorname{incl}^{\op}\dashv r^{\op}$, this pullback is left Kan extension $\operatorname{incl}_!$, which is fully faithful, preserves colimits, and sends inert representables to representables.
The Yoneda density formula on $(\Mol_n^+)^{\Inert}_{/B}$ (\cite[{Theorem~8.4.2.1, \href{https://kerodon.net/tag/03W2}{Tag\nobreakspace 03W2}}]{Lur18}, \cite[{Definition~8.4.1.15, \href{https://kerodon.net/tag/03VP}{Tag\nobreakspace 03VP}}]{Lur18}) writes the restriction of the fibre presheaf as the colimit of representables over its elements, which are the elements of $W$ with inert image in $\yo B$.
\end{proof}

\begin{lemma}[Generalized presentations are the augmentations with computad colimit $\Gen(B)$]
\label{lem:actnec-generalized-presentation-criterion}
Let $n\geq0$, and let $W=\colim_{z\in I}\yo E_z\to \yo B$ be an active-cartesian augmentation (\lk{lemma.8.3.18}{Lemma\nobreakspace 8.3.18\null }) with inert morphisms $v_z\colon E_z\inertto B$.
Then $W\to \yo B$ is a generalized presentation (\lk{definition.8.3.16}{Definition\nobreakspace 8.3.16\null }) if and only if the induced computad map $\colim_{z\in I}\Gen(E_z)\to\Gen(B)$ is an equivalence in $\Cpd_n$.
\end{lemma}
\begin{proof}[prf:actnec-generalized-presentation-criterion]
For every atom $A\in\Atom_n$ and every inert occurrence $j\colon A\inertto B$, orthogonality and right cancellation identify $\fib_j(\yo E_z(A)\to\Map_{\Mol_n^+}(A,B))$ with $\Map_{(\Mol_n^+)^{\Inert}_{/B}}(j,v_z)\simeq\fib_{\Gen(j)}(\Gen(E_z)(A)\to\Gen(B)(A))$ (\lk{section*.736}{Proposition\nobreakspace 7.2.38\null \nobreakspace\textup{{\textup  {(i)}}\null }}, \lk{theorem.2.6.2}{Theorem\nobreakspace 2.6.2\null }).
By universality of colimits in $\Spa$ \cite[{Corollary~7.7.3.23, \href{https://kerodon.net/tag/05V5}{Tag\nobreakspace 05V5}}]{Lur18} and complete compactness of atoms (\lk{lemma.3.3.13}{Lemma\nobreakspace 3.3.13\null }),
\[
  \fib_j\bigl(W(A)\to\Map_{\Mol_n^+}(A,B)\bigr)
  \;\simeq\;
  \fib_{\Gen(j)}\Bigl(\bigl(\colim_{z\in I}\Gen(E_z)\bigr)(A)\longrightarrow\Gen(B)(A)\Bigr),
\]
which is contractible for all $A$ and $j$ if and only if $\colim_{z\in I}\Gen(E_z)\xrightarrow{\simeq}\Gen(B)$ in $\Cpd_n$ (\lk{theorem.3.3.12}{Theorem\nobreakspace 3.3.12\null }).
\end{proof}

\begin{corollary}[Necklaces are generalized presentations and generalized presentations are Segal equivalences]
\label{cor:actnec-necklaces-generalized}
Let $n\geq0$.
Every necklace $(N_f,B,\nu_f)\in\cN_n$ (\lk{definition.8.3.3}{Definition\nobreakspace 8.3.3\null }) is a generalized presentation, and every generalized presentation $\nu\colon W\to \yo B$ is a $\Seg(\Mol_n^+)$-equivalence.
\end{corollary}
\begin{proof}[prf:actnec-necklaces-generalized]
Let $f\colon A\actto B$ be active in $\Mol_n^+$.
The necklace $N_f$ is a colimit of representables that are inert over $B$.
By \lk{lemma.8.3.18}{Lemma\nobreakspace 8.3.18\null } and \lk{lemma.8.3.19}{Lemma\nobreakspace 8.3.19\null }, it is a generalized presentation if and only if the map $\colim_{\lambda\in(\Atom_n)_{/\Gen(A)}}\Gen(f\lambda)\to\Gen(B)$ is an equivalence.
We show this by \lk{section*.892}{Lemma\nobreakspace 8.3.12\null \nobreakspace\textup{{\textup  {(iii)}}\null }}.
If $A$ is an atom, then $\id_A$ is terminal in $(\Atom_n)_{/\Gen(A)}$ and $f\circ\id_A$ has inert image $\id_B$.
If $A=A_2\circ_kA_1$ and the claim holds for $f_0$, $f_1$ and $f_2$, then \lk{section*.891}{Lemma\nobreakspace 8.3.12\null \nobreakspace\textup{{\textup  {(ii)}}\null }} for $\Psi=\Gen$ identifies the map for $f$ with $\Gen(B_2)\amalg_{\Gen(B_0)}\Gen(B_1)\to\Gen(B)$.
This is an equivalence, because $B\simeq B_2\circ_kB_1$ (\lk{section*.890}{Lemma\nobreakspace 8.3.12\null \nobreakspace\textup{{\textup  {(i)}}\null }}, \lk{section*.277}{Theorem\nobreakspace 3.2.3\null \nobreakspace\textup{{\textup  {(iii)}}\null }}).

Now let $\nu\colon W\to\yo B$ be a generalized presentation.
By \lk{lemma.8.3.18}{Lemma\nobreakspace 8.3.18\null }, $W\simeq\colim_{z\in I}\yo E_z$ over $\yo B$ for a small diagram of inert morphisms $E_z\inertto B$, and $\colim_{z\in I}\Gen(E_z)\simeq\Gen(B)$ by \lk{lemma.8.3.19}{Lemma\nobreakspace 8.3.19\null }.
For every $G\in\Seg(\Mol_n^+)$, applying \lk{proposition.8.3.13}{Proposition\nobreakspace 8.3.13\null } to the atomic cores of $E_z$ and of $B$ and \lk{corollary.8.3.9}{Corollary\nobreakspace 8.3.9\null } to this colimit gives
\[
  \Map_{\PSh(\Mol_n^+)}(W,G)
  \;\simeq\;\lim_{z\in I^{\op}}\lim_{(\Atom_n)_{/\Gen(E_z)}^{\op}}G(A)
  \;\simeq\;\lim_{(\Atom_n)_{/\Gen(B)}^{\op}}G(A)
  \;\simeq\;G(B).
\]
Hence $\nu$ is a $\Seg(\Mol_n^+)$-equivalence.
\end{proof}

\begin{lemma}[Generalized presentations are closed under inert pullback and inert gluing]
\label{lem:actnec-generalized-inert-closure}
Let $n\geq0$.
\begin{enumerate}[label=\textup{(\roman*)}]
  \item\ilb{item:actnec-generalized-inert-closure-pullback}
  For every generalized presentation $W\to \yo B$ and every inert morphism $j\colon D\inertto B$ of $\Mol_n^+$, the pullback $W|_D=W\times_{\yo B}\yo D\to \yo D$ is a generalized presentation.
  \item\ilb{item:actnec-generalized-inert-closure-gluing}
  Let $(B_z\inertto B)_{z\in I}$ be a small inert cocone in $\Mol_n^+$ for which the canonical map $\colim_{z\in I}\Gen(B_z)\to\Gen(B)$ is an equivalence in $\Cpd_n$.
  For every diagram of generalized presentations $(W_z\to \yo B_z)_{z\in I}$ over the diagram $(\yo B_z)_{z\in I}$, the induced map $\colim_{z\in I}W_z\to \yo B$ is a generalized presentation.
\end{enumerate}
\end{lemma}
\begin{proof}[prf:actnec-generalized-inert-closure]
\emph{Assertion~\lk{section*.905}{\textup{{\textup  {(i)}}\null }}.}
Pulling back along $\yo j\colon\yo D\to\yo B$ preserves active-cartesianness by pullback pasting.
For every atom $A\in\Atom_n$ and every inert $k\colon A\inertto D$, the fibre of $W|_D(A)\to\Map_{\Mol_n^+}(A,D)$ over $k$ is the fibre of $W(A)\to\Map_{\Mol_n^+}(A,B)$ over $j\circ k$.
This fibre is contractible, because $j\circ k$ is an inert occurrence of $A$ (\lk{section*.901}{Definition\nobreakspace 8.3.16\null \nobreakspace\textup{{\textup  {(2)}}\null }}).

\emph{Assertion~\lk{section*.906}{\textup{{\textup  {(ii)}}\null }}.}
For every $z\in I$, let $W_z\simeq\colim_{u\in I_z}\yo E_{z,u}$ be the presentation of \lk{lemma.8.3.18}{Lemma\nobreakspace 8.3.18\null } indexed by the elements of $W_z$ with inert image in $\yo B_z$.
The morphisms $B_z\inertto B_{z'}$ are inert, so these presentations are functorial in $z$.
Hence $\colim_{z\in I}W_z$ is the colimit of the representables $\yo E_{z,u}$, whose maps $E_{z,u}\inertto B_z\inertto B$ are inert.
By \lk{lemma.8.3.19}{Lemma\nobreakspace 8.3.19\null } for each $W_z$, its computad colimit is
\[
  \colim_{z\in I}\colim_{u\in I_z}\Gen(E_{z,u})
  \;\simeq\;\colim_{z\in I}\Gen(B_z)
  \;\simeq\;\Gen(B),
\]
so $\colim_{z\in I}W_z\to\yo B$ is a generalized presentation by the same lemma.
\end{proof}

\begin{construction}[Active image of an augmentation]
\label{con:actnec-active-image}
Let $n\geq0$ and let $g\colon B\actto P$ be an active morphism of $\Mol_n^+$.
Under $\PSh(\Mol_n^+)_{/\yo B}\simeq\PSh((\Mol_n^+)_{/B})$ \cite[{Corollary~8.4.9.6, \href{https://kerodon.net/tag/04BW}{Tag\nobreakspace 04BW}}]{Lur18}, define the \emph{active-image functor}
\[
  \operatorname{Im}_g\colon\PSh(\Mol_n^+)_{/\yo B}\longrightarrow\PSh(\Mol_n^+)_{/\yo P}
\]
to be left Kan extension along the inert-image functor $q_g\colon(\Mol_n^+)_{/B}\to(\Mol_n^+)_{/P}$, $(u\colon D\to B)\mapsto(\im_P(gu)\inertto P)$ (\lk{lemma.1.3.3}{Lemma\nobreakspace 1.3.3\null }).
The active factorization units $D\actto\im_P(gu)$ induce a natural morphism $W\to\operatorname{Im}_g W$ over $yg$.
\end{construction}

\begin{lemma}[Properties of active-image transport]
\label{lem:actnec-active-image-properties}
Let $n\geq0$ and let $g\colon B\actto P$ be an active morphism of $\Mol_n^+$, with $\operatorname{Im}_g$ as in \lk{construction.8.3.22}{Construction\nobreakspace 8.3.22\null }.
Then $\operatorname{Im}_g$ preserves small colimits and satisfies:
\begin{enumerate}[label=\textup{(\roman*)}]
  \item\ilb{item:actnec-active-image-properties-necklaces}
  For every active morphism $f\colon A\actto B$ of $\Mol_n^+$, $\operatorname{Im}_g(N_f)\simeq N_{g\circ f}$ over $\yo P$.
  \item\ilb{item:actnec-active-image-properties-generalized}
  If $W\to \yo B$ is a generalized presentation, then $\operatorname{Im}_g W\to \yo P$ is a generalized presentation.
  \item\ilb{item:actnec-active-image-properties-universal}
  For every augmentation $W\to\yo B$ and every active-cartesian augmentation $W'\to\yo P$, precomposition with $W\to\operatorname{Im}_g W$ induces an equivalence
  \[
    \Map_{/\yo P}(\operatorname{Im}_g W,W')\xrightarrow{\ \simeq\ }\Map_{/yg}(W,W').
  \]
\end{enumerate}
\end{lemma}
\begin{proof}[prf:actnec-active-image-properties]
Left Kan extension preserves small colimits, and functoriality of inert images (\lk{lemma.1.3.3}{Lemma\nobreakspace 1.3.3\null }) gives~\lk{section*.908}{\textup{{\textup  {(i)}}\null }}.
For~\lk{section*.910}{\textup{{\textup  {(iii)}}\null }}, the fibre presheaf of an active-cartesian $W'\to \yo P$ inverts every active unit $gu\to q_g(u)$ (\lk{lemma.8.3.18}{Lemma\nobreakspace 8.3.18\null }), so restriction along $q_g$ agrees on $W'$ with restriction along postcomposition by $g$, and the left Kan extension adjunction gives the asserted equivalence.
For~\lk{section*.909}{\textup{{\textup  {(ii)}}\null }}, write $W\simeq\colim_{z\in I}\yo E_z$ over $\yo B$ with $v_z\colon E_z\inertto B$ inert (\lk{lemma.8.3.18}{Lemma\nobreakspace 8.3.18\null }).
Applying \lk{lemma.8.3.19}{Lemma\nobreakspace 8.3.19\null } and \lk{corollary.8.3.20}{Corollary\nobreakspace 8.3.20\null } to $N_{g_z}\to \yo\im_P(gv_z)$ ($g_z\colon E_z\actto\im_P(gv_z)$) and \lk{corollary.8.3.9}{Corollary\nobreakspace 8.3.9\null } gives
\[
  \colim_{z\in I}\Gen\bigl(\im_P(gv_z)\bigr)
  \;\simeq\;\colim_{\lambda\in(\Atom_n)_{/\Gen(B)}}\Gen(g\lambda)
  \;\simeq\;\Gen(P),
\]
so $\operatorname{Im}_g W\to \yo P$ is a generalized presentation by \lk{lemma.8.3.19}{Lemma\nobreakspace 8.3.19\null }.
\end{proof}

\begin{lemma}[Atomic-core lifts into diagrams of generalized presentations are contractible]
\label{lem:actnec-atomic-core-lifts}
Let $n\geq0$, and let $(W_z\to \yo B_z)_{z\in I}$ be a small diagram of generalized presentations in $\PSh(\Mol_n^+)$ whose target transition morphisms $B_z\inertto B_{z'}$ are inert.
Then the space of natural transformations $(\operatorname{Core}_{B_z})_{z\in I}\to(W_z)_{z\in I}$ over $(\yo B_z)_{z\in I}$ is contractible.
\end{lemma}
\begin{proof}[prf:actnec-atomic-core-lifts]
For every arrow $u\colon z\to z'$ in $I$, the space of maps $\operatorname{Core}_{B_z}\to W_{z'}$ over $yu\colon \yo B_z\to \yo B_{z'}$ is
\[
  \lim_{(e\colon A\inertto B_z)\in(\Atom_n)_{/\Gen(B_z)}^{\op}}
  \fib_{u\circ e}\bigl(W_{z'}(A)\to\Map_{\Mol_n^+}(A,B_{z'})\bigr),
\]
a limit of contractible spaces since $u\circ e$ is inert (\lk{definition.8.3.16}{Definition\nobreakspace 8.3.16\null }).
The space of natural transformations $(\operatorname{Core}_{B_z})\to(W_z)$ over $(\yo B_z)$ is the end of these mapping-space fibres over $\TwAr(I)$ \cite[{Proposition~5.1}]{HGN17}, hence contractible.
\end{proof}

\begin{theorem}[Active probes are initial among generalized probes]
\label{thm:actnec-active-probe-initiality}
Let $n\geq0$, let $T\in\Mol_n^+$, and let $\cG_n^0\hookrightarrow\cG_n$ be an essentially small full subcategory containing $\cN_n$ (\lk{definition.8.3.17}{Definition\nobreakspace 8.3.17\null }).
Then every full inclusion in the commutative square
\[
  \dg{111}{121.01779pt}{32.03116pt}{32.03116pt}
\]
is initial.
\end{theorem}
\begin{proof}[prf:actnec-active-probe-initiality]
Enlarge $\cG_n^0$ to an essentially small full subcategory $\cG_n^1\hookrightarrow\cG_n$ closed under inert pullbacks (\lk{section*.905}{Lemma\nobreakspace 8.3.21\null \nobreakspace\textup{{\textup  {(i)}}\null }}).

\emph{Step~1: $\cJ_{\cG_n^1}^{\Act}(T)\hookrightarrow\cJ_{\cG_n^1}(T)$ is initial.}
For every $q=(T\xrightarrow{\alpha}B,\,W\to \yo B)\in\cJ_{\cG_n^1}(T)$ with factorization $T\xactto[a]D\xinertto[j]B$, orthogonality of active maps to $j$ (\lk{theorem.7.1.41}{Theorem\nobreakspace 7.1.41\null }, \lk{convention.7.1.47}{Convention\nobreakspace 7.1.47\null }) and the pullback universal property of $W|_D=W\times_{\yo B}\yo D$ (\lk{section*.905}{Lemma\nobreakspace 8.3.21\null \nobreakspace\textup{{\textup  {(i)}}\null }}) make $q_D=(T\xactto[a]D,\,W|_D\to \yo D)\to q$ terminal in $\cJ_{\cG_n^1}^{\Act}(T)_{/q}$.
Hence $\cJ_{\cG_n^1}^{\Act}(T)\hookrightarrow\cJ_{\cG_n^1}(T)$ is initial (\lk{section*.3053}{Proposition\nobreakspace A.1.3\null \nobreakspace\textup{{\textup  {(ii)}}\null }}).

\emph{Step~2: $\cJ_{\Act}(T)\hookrightarrow\cJ_{\cG_n^1}^{\Act}(T)$ is initial.}
Fix $q=(T\xactto[a]B,\,W\to \yo B)\in\cJ_{\cG_n^1}^{\Act}(T)$, and let $s_q=(T\xactto[a]B,\,\operatorname{Core}_B\to \yo B)\to q$ be the atomic-core lift of \lk{lemma.8.3.24}{Lemma\nobreakspace 8.3.24\null }.
Write $\cJ_q=\cJ_{\Act}(T)_{/q}$ and let $\cJ_q^0$ be its full subcategory with target $B$ and comparison map $\id_B$.
For $p=(T\xactto[a']B',N_f\to \yo B',g\colon B'\to B,\psi\colon N_f\to W)$ in $\cJ_q$, left cancellation makes $g$ active (\lk{section*.86}{Proposition\nobreakspace 1.2.15\null \nobreakspace\textup{{\textup  {(iv)}}\null }}, \lk{lemma.8.1.9}{Lemma\nobreakspace 8.1.9\null }).
The universal property of the active image factors $\psi$ through $N_f\to N_{g\circ f}\to W$ (\lk{lemma.8.3.23}{Lemma\nobreakspace 8.3.23\null }).
Let $\bar p$ be the resulting object of $\cJ_q^0$ with augmentation $N_{g\circ f}\to \yo B$.
For every $v\in\cJ_q^0$, the comparison $\Map_{\cJ_q^0}(\bar p,v)\to\Map_{\cJ_q}(p,v)$ is an equivalence: it is the equivalence of \lk{section*.910}{Lemma\nobreakspace 8.3.23\null \nobreakspace\textup{{\textup  {(iii)}}\null }} on the fibres over the specified maps to $W$.
Hence the inclusion $\cJ_q^0\hookrightarrow\cJ_q$ has a left adjoint.
The object $s_q$ is initial in $\cJ_q^0$: the spaces of maps from $\operatorname{Core}_B$ to the augmentation at $v$ and to $W$ over $\yo B$ are contractible (\lk{lemma.8.3.24}{Lemma\nobreakspace 8.3.24\null }), so the fibre over the specified map to $W$ is contractible.
The adjunction and this initial object give $\abs{\cJ_q}\simeq\ast$.
Thus $\cJ_{\Act}(T)\hookrightarrow\cJ_{\cG_n^1}^{\Act}(T)$ is initial (\lk{section*.3053}{Proposition\nobreakspace A.1.3\null \nobreakspace\textup{{\textup  {(ii)}}\null }}).

\emph{Step~3: the remaining inclusions are initial.}
By Steps~1 and~2, $\cJ_{\Act}(T)\hookrightarrow\cJ_{\cG_n^1}(T)$ is initial \cite[{Proposition~7.2.1.6, \href{https://kerodon.net/tag/02N6}{Tag\nobreakspace 02N6}}]{Lur18}.
Because slices of $\cJ_{\Act}(T)$ over every object of $\cJ_{\cG_n^0}^{\Act}(T)$, $\cJ_{\cG_n^0}(T)$, and $\cJ(T)$ coincide with those in $\cJ_{\cG_n^1}(T)$, the inclusions from $\cJ_{\Act}(T)$ into all three are initial.
Left cancellation \cite[{Proposition~7.2.1.6, \href{https://kerodon.net/tag/02N6}{Tag\nobreakspace 02N6}}]{Lur18} makes the remaining inclusions in the square initial.
\end{proof}

\begin{corollary}[The necklace functor is computed on active probes]
\label{cor:actnec-necklace-functor-active-probes}
Let $n\geq0$, let $T\in\Mol_n^+$, and let $\cG_n^0\hookrightarrow\cG_n$ be an essentially small full subcategory containing $\cN_n$ (\lk{definition.8.3.17}{Definition\nobreakspace 8.3.17\null }).
Then for every $F\in\PSh(\Mol_n^+)$, the restriction maps induce natural equivalences
\begin{equations*}[rL]
  (\NecOp F)(T)
  &\xleftarrow{\ \simeq\ }\colim_{(T\actto B,\,N_f\to \yo B)\in\cJ_{\Act}(T)^{\op}}\Map_{\PSh(\Mol_n^+)}(N_f,F)\\
  &\xrightarrow{\ \simeq\ }\colim_{(T\actto B,\,W\to \yo B)\in\cJ_{\cG_n^0}^{\Act}(T)^{\op}}\Map_{\PSh(\Mol_n^+)}(W,F).
\end{equations*}
\end{corollary}
\begin{proof}[prf:actnec-necklace-functor-active-probes]
By \lk{theorem.8.3.25}{Theorem\nobreakspace 8.3.25\null }, the opposite inclusions $\cJ_{\Act}(T)^{\op}\hookrightarrow\cJ(T)^{\op}$ and $\cJ_{\Act}(T)^{\op}\hookrightarrow\cJ_{\cG_n^0}^{\Act}(T)^{\op}$ are final, so \cite[{dual of Corollary~7.2.2.3, \href{https://kerodon.net/tag/02XR}{Tag\nobreakspace 02XR}}]{Lur18} gives both equivalences.
\end{proof}

\section{Realization fibrations}\label{sec:actnec-realization-fibrations}

We establish a fibrewise criterion for functors along which pullback commutes with groupoid completion (\lk{proposition.8.4.4}{Proposition\nobreakspace 8.4.4\null }), together with stability under finite products (\lk{lemma.8.4.5}{Lemma\nobreakspace 8.4.5\null }).

\begin{lemma}[A category over $\cA$ is the colimit of its pullbacks to simplices of $\cA$]
\label{lem:actnec-simplex-descent}
Let $p\colon\cC\to\cA$ be a functor of small $\infty$-categories.
Write $\operatorname{El}(\cA)=\Delta\times_{\CatInf}(\CatInf)_{/\cA}$ for the $\infty$-category of simplices $\sigma\colon[m]\to\cA$.
\begin{enumerate}[label=\textup{(\roman*)}]
  \item\ilb{item:actnec-simplex-descent-colimit}
  The canonical cocone induces an equivalence
  \[
    \colim_{([m],\sigma)\in\operatorname{El}(\cA)}\cC\mathop{\times}_{\cA}[m]\xrightarrow{\ \simeq\ }\cC
    \qquad\text{in }\CatInf,
  \]
  naturally in $\cC\in(\CatInf)_{/\cA}$.
  \item\ilb{item:actnec-simplex-descent-test}
  Let $p'\colon\cC'\to\cA$ be a functor of small $\infty$-categories and let $g\colon\cC\to\cC'$ be a functor over $\cA$.
  Suppose that for every $m\geq0$ and every simplex $\sigma\colon[m]\to\cA$, the induced map $\abs{\cC\times_\cA[m]}\to\abs{\cC'\times_\cA[m]}$ is an equivalence.
  Then for every functor $r\colon\cD\to\cA$ of small $\infty$-categories, the induced map $\abs{\cC\times_\cA\cD}\to\abs{\cC'\times_\cA\cD}$ is an equivalence.
\end{enumerate}
\end{lemma}
\begin{proof}[prf:actnec-simplex-descent]
\emph{Assertion~\lk{section*.915}{\textup{{\textup  {(i)}}\null }}.}
Let $N_1\colon\CatInf\hookrightarrow\PSh(\Delta)$ be the Segal nerve (\lk{theorem.A.3.6}{Theorem\nobreakspace A.3.6\null }).
Because the essential image of $N_1$ is an accessible localization of $\PSh(\Delta)$ (\lk{theorem.A.3.6}{Theorem\nobreakspace A.3.6\null }), $N_1$ is a fully faithful right adjoint; hence it preserves small limits \cite[{Corollary~7.1.4.28, \href{https://kerodon.net/tag/02KE}{Tag\nobreakspace 02KE}}]{Lur18} and reflects small colimits, since for every $\cX\in\CatInf$, mapping into $N_1\cX$ in $\PSh(\Delta)$ computes colimit cocones into $\cX$ in $\CatInf$.
For every $[m],[k]\in\Delta$, full faithfulness of $\Delta=\Theta_1\hookrightarrow\CatInf$ (\lk{section*.50}{Proposition\nobreakspace 1.1.21\null \nobreakspace\textup{{\textup  {(i)}}\null }}) identifies $N_1[m]$ with the representable presheaf $\yo_\Delta[m]\in\PSh(\Delta)$.
Because $N_1$ is fully faithful, $\operatorname{El}(\cA)$ identifies with $\Delta\times_{\PSh(\Delta)}\PSh(\Delta)_{/N_1\cA}$, so \cite[{Theorem~8.4.2.1, \href{https://kerodon.net/tag/03W2}{Tag\nobreakspace 03W2}}]{Lur18} and \cite[{Definition~8.4.1.15, \href{https://kerodon.net/tag/03VP}{Tag\nobreakspace 03VP}}]{Lur18} give $N_1\cA\simeq\colim_{([m],\sigma)\in\operatorname{El}(\cA)}\yo_\Delta[m]$ in $\PSh(\Delta)$.
Since colimits in $\PSh(\Delta)$ are universal (\cite[{Corollary~7.7.3.23, \href{https://kerodon.net/tag/05V5}{Tag\nobreakspace 05V5}}]{Lur18}, \cite[{Proposition~7.1.8.2 and its dual, \href{https://kerodon.net/tag/05QG}{Tag\nobreakspace 05QG}}]{Lur18}) and $N_1$ preserves pullbacks,
\[
  N_1\cC
  \simeq\colim_{([m],\sigma)\in\operatorname{El}(\cA)}N_1\cC\mathop{\times}_{N_1\cA}\yo_\Delta[m]
  \simeq\colim_{([m],\sigma)\in\operatorname{El}(\cA)}N_1\bigl(\cC\mathop{\times}_{\cA}[m]\bigr).
\]
Reflection of colimits makes the canonical cocone a colimit cocone in $\CatInf$, naturally in $\cC\in(\CatInf)_{/\cA}$.

\emph{Assertion~\lk{section*.916}{\textup{{\textup  {(ii)}}\null }}.}
Let $r\colon\cD\to\cA$ be a functor of small $\infty$-categories.
Applying~\lk{section*.915}{\textup{{\textup  {(i)}}\null }} to $\cC\times_\cA\cD\to\cD$ and pasting pullbacks \cite[{Proposition~7.6.2.40, \href{https://kerodon.net/tag/03FZ}{Tag\nobreakspace 03FZ}}]{Lur18} gives
\[
  \cC\mathop{\times}_{\cA}\cD
  \simeq\colim_{([m],\tau)\in\operatorname{El}(\cD)}\bigl(\cC\mathop{\times}_{\cA}\cD\bigr)\mathop{\times}_{\cD}[m]
  \simeq\colim_{([m],\tau)\in\operatorname{El}(\cD)}\cC\mathop{\times}_{\cA}[m],
\]
where the last pullback is formed along $r\circ\tau$.
By naturality of~\lk{section*.915}{\textup{{\textup  {(i)}}\null }}, $g\times_\cA\id_\cD$ is the colimit over $([m],\tau)\in\operatorname{El}(\cD)$ of $\cC\times_\cA[m]\to\cC'\times_\cA[m]$ along $r\circ\tau$.
Since $\abs{-}\colon\CatInf\to\Spa$ is a left adjoint (\lk{convention.1.1.30}{Convention\nobreakspace 1.1.30\null }, \lk{section*.54}{Proposition\nobreakspace 1.1.24\null \nobreakspace\textup{{\textup  {(i)}}\null }}) and preserves small colimits \cite[{Corollary~7.1.4.28, \href{https://kerodon.net/tag/02KE}{Tag\nobreakspace 02KE}}]{Lur18}, $\abs{\cC\times_\cA\cD}\to\abs{\cC'\times_\cA\cD}$ is a colimit of equivalences, hence an equivalence.
\end{proof}

\begin{definition}[Realization fibrations]
\label{def:actnec-homotopy-flat}
A functor $\phi\colon\cE\to\cB$ of small $\infty$-categories is a \emph{realization fibration} (\cite[{Definition~3.14}]{BEBdBP24} for simplicial spaces) if for every functor $q\colon\cD\to\cB$ of small $\infty$-categories, the comparison map
\[
  \abs{\cE\mathop{\times}_{\cB}\cD}\longrightarrow\abs{\cE}\mathop{\times}_{\abs{\cB}}\abs{\cD}
\]
induced by the projections $\cE\times_\cB\cD\to\cE$, $\cE\times_\cB\cD\to\cD$ and the commutative square over $\cB$ is an equivalence in $\Spa$.
\end{definition}

\begin{notation}[Comma replacement of a functor]
\label{not:actnec-comma-replacement}
For a functor $\phi\colon\cE\to\cB$ of small $\infty$-categories, put $\overline\cE=\Fun([1],\cB)\times_{\ev_1,\cB}\cE$, regarded over $\cB$ via $\ev_0$, and write $s\colon\cE\to\overline\cE$ for the functor $e\mapsto(\id_{\phi(e)},e)$ over $\cB$.
For every object $b\in\cB$, write $\cE_b=\{b\}\times_\cB\cE$ for the fibre of $\phi$ over $b$, write $b/\phi=\{b\}\times_{\ev_0,\cB}\overline\cE$ for the comma category, and let $j_b\colon\cE_b\to b/\phi$ be the restriction $e\mapsto(\id_b,e)$ of $s$ to fibres over $b$.
\end{notation}

The next criterion is a comma-category variant of Rezk's criterion, which tests the maps from the fibre over each vertex of a simplex to the pullback over that simplex (\cite[{Rezk's criterion}]{BEBdBP24}).

\begin{proposition}[Initial fibres and invertible transitions give realization fibrations]
\label{prop:actnec-fiberwise-flatness}
Let $\phi\colon\cE\to\cB$ be a functor of small $\infty$-categories, with \lk{notation.8.4.3}{Notation\nobreakspace 8.4.3\null }.
\begin{enumerate}[label=\textup{(\roman*)}]
  \item\ilb{item:actnec-fiberwise-flatness-initial}
  Suppose that for every object $b\in\cB$, the fibre inclusion $j_b\colon\cE_b\to b/\phi$ is initial.
  Then for every functor $\cD\to\cB$ of small $\infty$-categories, $s$ induces an equivalence
  \[
    \abs{\cE\mathop{\times}_{\cB}\cD}\xrightarrow{\ \simeq\ }\abs{\overline\cE\mathop{\times}_{\cB}\cD}.
  \]
  \item\ilb{item:actnec-fiberwise-flatness-flat}
  Suppose in addition that for every morphism $f\colon b\to b'$ of $\cB$, the transition functor $f^*\colon b'/\phi\to b/\phi$ induces an equivalence $\abs{b'/\phi}\xrightarrow{\simeq}\abs{b/\phi}$.
  Then $\phi$ is a realization fibration (\lk{definition.8.4.2}{Definition\nobreakspace 8.4.2\null }).
\end{enumerate}
\end{proposition}
\begin{proof}[prf:actnec-fiberwise-flatness]
\emph{Assertion~\lk{section*.918}{\textup{{\textup  {(i)}}\null }}.}
By \lk{section*.916}{Lemma\nobreakspace 8.4.1\null \nobreakspace\textup{{\textup  {(ii)}}\null }} applied to $s\colon\cE\to\overline\cE$ over $\cB$, it suffices to treat $\cD=[m]$ with a simplex $\sigma\colon[m]\to\cB$.
Put $b=\sigma(0)$, $X=\cE\times_\cB[m]$, and $\overline X=\overline\cE\times_\cB[m]$, and write $s_\sigma\colon X\to\overline X$ for the pullback of $s$.
Let $i\colon\cE_b\hookrightarrow X$ and $i'\colon b/\phi\hookrightarrow\overline X$ be the fibre inclusions over $0\in[m]$.
Then $s_\sigma\circ i\simeq i'\circ j_b$.
Initial functors induce equivalences of groupoid completions (\cite[{Proposition~7.2.1.5(1), \href{https://kerodon.net/tag/02N5}{Tag\nobreakspace 02N5}}]{Lur18}).
Because $j_b$ is initial by hypothesis, it suffices to show that $i$ and $i'$ are initial.

\emph{Step~1: $i$ is initial.}
The functor $[m]\to\{0\}\times_{\ev_0,[m]}\Fun([1],[m])$, $t\mapsto(0\leq t)$, composed with $\sigma$ defines a functor $[m]\to\{b\}\times_{\ev_0,\cB}\Fun([1],\cB)$ over $\cB$ via $\ev_1$.
An object of $X$ is a triple $(e,t,\lambda)$ with $e\in\cE$, $t\in[m]$ and $\lambda\colon\sigma(t)\xrightarrow{\simeq}\phi(e)$.
Taking the fibre product over $\cB$ with $\id_\cE$ defines a functor $\psi\colon X\to b/\phi$, $\psi(e,t,\lambda)=(\lambda\circ\sigma(0\leq t),e)$, satisfying $\psi\circ i\simeq j_b$.
Fix $x=(e,t,\lambda)\in X$ and put $\beta=\lambda\circ\sigma(0\leq t)\colon b\to\phi(e)$.
The functor $\psi$ induces a map of right fibrations over $\cE_b$,
\[
  \cE_b\mathop{\times}_{X}X_{/x}\longrightarrow\cE_b\mathop{\times}_{b/\phi}(b/\phi)_{/\psi(x)}.
\]
Fix $e'\in\cE_b$, and identify $\phi(e')$ with $b$ along its structure equivalence.
The fibre of this map over $e'$ is $\Map_X((e',0),x)\to\Map_{b/\phi}((\id_b,e'),(\beta,e))$.
Because mapping spaces of fibre products are fibre products of mapping spaces and $\Map_{[m]}(0,t)\simeq\ast$ maps to $\beta$ under $\sigma$, the source fibre satisfies
\[
  \Map_X\bigl((e',0),x\bigr)\simeq\{\beta\}\mathop{\times}_{\Map_\cB(b,\phi(e))}\Map_\cE(e',e).
\]
For the target fibre, $b/\phi=\{b\}\times_{\ev_0,\cB}\Fun([1],\cB)\times_{\ev_1,\cB}\cE$ gives
\begin{equations*}[rL]
  \Map_{b/\phi}\bigl((\id_b,e'),(\beta,e)\bigr)
  &\simeq\{\id_b\}\mathop{\times}_{\Map_\cB(b,b)}\Map_{\Fun([1],\cB)}(\id_b,\beta)\\
  &\qquad\mathop{\times}_{\Map_\cB(b,\phi(e))}\Map_\cE(e',e),
\end{equations*}
where the first map sends a square to its source edge and the second sends a square to its target edge.
By the end formula \cite[{Proposition~5.1}]{HGN17},
\[
  \Map_{\Fun([1],\cB)}(\id_b,\beta)
  \simeq\Map_\cB(b,b)\mathop{\times}_{\Map_\cB(b,\phi(e))}\Map_\cB(b,\phi(e)),
\]
formed along $\beta_*\colon g\mapsto\beta\circ g$ and $\id\colon h\mapsto h$, with source and target components given by the two projections.
Taking the fibre over $\id_b\in\Map_\cB(b,b)$ yields $\{\beta\}\times_{\Map_\cB(b,\phi(e))}\Map_\cB(b,\phi(e))\simeq\{\beta\}$ over $\Map_\cB(b,\phi(e))$.
Substituting this into the target-fibre formula gives
\[
  \Map_{b/\phi}\bigl((\id_b,e'),(\beta,e)\bigr)
  \simeq\{\beta\}\mathop{\times}_{\Map_\cB(b,\phi(e))}\Map_\cE(e',e).
\]
Both mapping spaces are therefore base changes along $\Map_\cE(e',e)\to\Map_\cB(b,\phi(e))$ of contractible spaces over the point $\beta$.
The map induced by $\psi$ is the base change of a map between these contractible spaces, so it is an equivalence.
Equivalences of right fibrations are detected fibrewise, so $\cE_b\times_X X_{/x}\simeq\cE_b\times_{b/\phi}(b/\phi)_{/\psi(x)}$.
The right-hand side is weakly contractible because $j_b$ is initial (\lk{section*.3053}{Proposition\nobreakspace A.1.3\null \nobreakspace\textup{{\textup  {(ii)}}\null }}), so $i$ is initial by the same criterion.

\emph{Step~2: $i'$ is initial.}
The projection $\ev_0\colon\overline\cE\to\cB$ is a cartesian fibration \cite[{Corollary~5.3.7.3, \href{https://kerodon.net/tag/0478}{Tag\nobreakspace 0478}}]{Lur18}, so its pullback $p_{\overline X}\colon\overline X\to[m]$ along $\sigma$ is a cartesian fibration \cite[{Remark~5.1.4.6, \href{https://kerodon.net/tag/01UF}{Tag\nobreakspace 01UF}}]{Lur18}.
Fix $x\in\overline X$ over $t\in[m]$, and choose a $p_{\overline X}$-cartesian morphism $u\colon x'\to x$ lifting $0\leq t$, so that $x'\in b/\phi$.
For every $y\in b/\phi$, \cite[{Proposition~5.1.2.1, \href{https://kerodon.net/tag/01TL}{Tag\nobreakspace 01TL}}]{Lur18} gives a cartesian square
\[
  \dg{112}{150.7489pt}{27.5949pt}{27.5949pt}
\]
Because $\Map_{[m]}(0,0)$ and $\Map_{[m]}(0,t)$ are contractible, $u_*\colon\Map_{\overline X}(y,x')\to\Map_{\overline X}(y,x)$ is an equivalence for every $y\in b/\phi$.
Since $\Map_{[m]}(0,0)\simeq\ast$, the fibre inclusion $i'\colon b/\phi\hookrightarrow\overline X$ is fully faithful, so for every $(y,v)\in(b/\phi)\times_{\overline X}\overline X_{/x}$ the mapping space to $(x',u)$ identifies with $\fib_v(u_*)\simeq\ast$.
Thus $(x',u)$ is terminal in $(b/\phi)\times_{\overline X}\overline X_{/x}$, which is therefore weakly contractible, and $i'$ is initial (\lk{section*.3053}{Proposition\nobreakspace A.1.3\null \nobreakspace\textup{{\textup  {(ii)}}\null }}).

Combining Steps~1 and~2, $\abs{i}$, $\abs{i'}$, and $\abs{j_b}$ are equivalences.
From $\abs{s_\sigma}\circ\abs{i}\simeq\abs{i'}\circ\abs{j_b}$, two-out-of-three shows that $\abs{s_\sigma}$ is an equivalence, proving~\lk{section*.918}{\textup{{\textup  {(i)}}\null }}.

\emph{Assertion~\lk{section*.919}{\textup{{\textup  {(ii)}}\null }}.}
Let $F\colon\cB^{\op}\to\CatInf$ classify the cartesian fibration $\ev_0\colon\overline\cE\to\cB$ \cite[{Theorem~3.2.0.1}]{Lur09}, whose fibre over every $b\in\cB$ is $b/\phi$ and whose transition functor along every morphism $f\colon b\to b'$ of $\cB$ is $f^*$.
By hypothesis, $\abs{F}\colon\cB^{\op}\to\Spa$ sends every morphism to an equivalence, so it takes values in an essentially small subgroupoid of $\Spa$.
By the adjunction of \lk{section*.54}{Proposition\nobreakspace 1.1.24\null \nobreakspace\textup{{\textup  {(i)}}\null }}, it factors along the unit $\eta_\cB^{\op}\colon\cB^{\op}\to\abs{\cB}^{\op}$ through a functor $\overline F\colon\abs{\cB}^{\op}\to\Spa$ classifying a map of spaces $\cF\to\abs{\cB}$ (\lk{proposition.A.1.2}{Proposition\nobreakspace A.1.2\null }).
Let $q\colon\cD\to\cB$ be a functor of small $\infty$-categories; the pullback cartesian fibration $\overline\cE\times_\cB\cD\to\cD$ is classified by $F\circ q^{\op}$.
By \lk{lemma.8.3.7}{Lemma\nobreakspace 8.3.7\null } and universality of colimits in $\Spa$ \cite[{Corollary~7.7.3.23, \href{https://kerodon.net/tag/05V5}{Tag\nobreakspace 05V5}}]{Lur18},
\[
  \abs{\overline\cE\mathop{\times}_{\cB}\cD}
  \simeq\colim_{x\in\cD^{\op}}\abs{F(q(x))}
  \simeq\colim_{x\in\cD^{\op}}\cF\mathop{\times}_{\abs{\cB}}\{\eta_\cB(q(x))\}
  \simeq\cF\mathop{\times}_{\abs{\cB}}\abs{\cD}.
\]
Here the points $\eta_\cB(q(x))$ form the diagram $\cD^{\op}\to\abs{\cD}^{\op}\simeq\abs{\cD}\xrightarrow{\abs{q}}\abs{\cB}$ in $\Spa_{/\abs{\cB}}$, where the equivalence reverses paths, and the colimit of this diagram is $\abs{q}$.
Applying naturality of \lk{lemma.8.3.7}{Lemma\nobreakspace 8.3.7\null } to the terminal morphism $(\overline\cE\to\cB)\to(\cB\xrightarrow{\id_\cB}\cB)$ in $\mathrm{Cart}(\cB)$ and evaluating on $q\colon(\cD,q)\to(\cB,\id_\cB)$ yields an equivalence of commutative squares in $\Spa$,
\[
  \dg{113}{90.42593pt}{26.98598pt}{29.83176pt}
  \quad\xrightarrow{\ \simeq\ }\quad
  \dg{114}{98.29544pt}{26.84717pt}{29.69295pt}
\]
Because the right-hand square is cartesian in $\Spa$, the left-hand square is cartesian in $\Spa$.
Finally, $s\colon\cE\to\overline\cE$ over $\cB$ induces a morphism from the comparison square for $\abs{\cE\times_\cB\cD}$ to that for $\abs{\overline\cE\times_\cB\cD}$ that is the identity on $\abs{\cD}$ and $\abs{\cB}$ and an equivalence on the top two corners by~\lk{section*.918}{\textup{{\textup  {(i)}}\null }} applied to $\cD$ and to $\cB$.
Hence the comparison square for $\abs{\cE\times_\cB\cD}$ is cartesian in $\Spa$, so $\phi$ is a realization fibration (\lk{definition.8.4.2}{Definition\nobreakspace 8.4.2\null }).
\end{proof}

\begin{lemma}[Functors into spaces and finite products of realization fibrations are realization fibrations]
\label{lem:actnec-flat-examples}
\begin{enumerate}[label=\textup{(\roman*)}]
  \item\ilb{item:actnec-flat-examples-space}
  If $\phi\colon\cE\to\cB$ is a functor of small $\infty$-categories and $\cB$ is a space, then $\phi$ is a realization fibration.
  \item\ilb{item:actnec-flat-examples-products}
  For every finite set $I$ and every family $\{\phi_i\colon\cE_i\to\cB_i\}_{i\in I}$ of realization fibrations of small $\infty$-categories, the product functor $\prod_{i\in I}\phi_i\colon\prod_{i\in I}\cE_i\to\prod_{i\in I}\cB_i$ is a realization fibration.
\end{enumerate}
\end{lemma}
\begin{proof}[prf:actnec-flat-examples]
\emph{Assertion~\lk{section*.921}{\textup{{\textup  {(i)}}\null }}.}
Assume that $\cB$ is a space.
The functors $i_0\colon[0]\to[1]$ ($0\mapsto0$) and $p_0\colon[1]\to[0]$ satisfy $p_0\circ i_0=\id_{[0]}$, with the natural transformation $i_0\circ p_0\Rightarrow\id_{[1]}$ whose component at $t\in[1]$ is $0\leq t$.
Applying $\Fun(-,\cB)$ yields $\ev_0\colon\Fun([1],\cB)\to\cB$ and the constant-arrow functor $c\colon\cB\to\Fun([1],\cB)$ satisfying $\ev_0\circ c\simeq\id_\cB$ and $c\circ\ev_0\Rightarrow\id_{\Fun([1],\cB)}$.
Because $\cB$ is a space, every morphism of $\cB$ is invertible, so $\ev_0$ is an equivalence with inverse $c$.
Pulling back shows that for every $b\in\cB$, $j_b\colon\cE_b\to b/\phi$ is an equivalence (hence initial), and for every morphism $f\colon b\to b'$ of $\cB$, $f^*\colon b'/\phi\to b/\phi$ is an equivalence.
Applying \lk{section*.919}{Proposition\nobreakspace 8.4.4\null \nobreakspace\textup{{\textup  {(ii)}}\null }} shows that $\phi$ is a realization fibration.

\emph{Assertion~\lk{section*.922}{\textup{{\textup  {(ii)}}\null }}.}
For small $\infty$-categories $\cC,\cC'$, the functor $\cC\to\ast$ is a realization fibration by~\lk{section*.921}{\textup{{\textup  {(i)}}\null }}; testing against $\cC'\to\ast$ yields $\abs{\cC\times\cC'}\xrightarrow{\simeq}\abs{\cC}\times\abs{\cC'}$, so $\abs{-}$ preserves binary products.
Given realization fibrations $\phi_1\colon\cE_1\to\cB_1$ and $\phi_2\colon\cE_2\to\cB_2$ and $q=(q_1,q_2)\colon\cD\to\cB_1\times\cB_2$, put $\cD_2=\cE_2\times_{\cB_2}\cD$ over $\cB_1$ via $q_1$.
Then $(\cE_1\times\cE_2)\times_{\cB_1\times\cB_2}\cD\simeq\cE_1\times_{\cB_1}\cD_2$, so applying realization-fibration pullback to $\phi_1$ and $\phi_2$ together with binary product preservation of $\abs{-}$ gives
\begin{equations*}[rL]
  \abs{(\cE_1\times\cE_2)\mathop{\times}_{\cB_1\times\cB_2}\cD}
  &\simeq\abs{\cE_1\mathop{\times}_{\cB_1}\cD_2}
  \simeq\abs{\cE_1}\mathop{\times}_{\abs{\cB_1}}\Bigl(\abs{\cE_2}\mathop{\times}_{\abs{\cB_2}}\abs{\cD}\Bigr)\\
  &\simeq\bigl(\abs{\cE_1}\times\abs{\cE_2}\bigr)\mathop{\times}_{\abs{\cB_1}\times\abs{\cB_2}}\abs{\cD}
  \simeq\abs{\cE_1\times\cE_2}\mathop{\times}_{\abs{\cB_1\times\cB_2}}\abs{\cD}.
\end{equations*}
Thus $\phi_1\times\phi_2$ is a realization fibration.
For a general finite set $I$, the empty product $\ast\to\ast$ is a realization fibration by~\lk{section*.921}{\textup{{\textup  {(i)}}\null }}, and induction on $\# I$ completes the proof.
\end{proof}

\section{Inert lifting and dualities}\label{sec:actnec-inert-lifting}

We prove that every objectwise-inert natural transformation between realizations of active--inert-preserving functors $\prod_{k=1}^p\Mol_{a_k}^+\to\Mol_n^+$ lifts uniquely up to contractible choice along $\rho_n$, provided that the source functor sends tuples of $a_k$-atoms into $\Atom_n$ (\lk{theorem.8.5.5}{Theorem\nobreakspace 8.5.5\null }).
This implies that automorphisms of $\Mol_k^+$ over $\rho_k$ form a contractible space (\lk{lemma.8.5.6}{Lemma\nobreakspace 8.5.6\null }).
The cell-reversal dualities on $\Mol_n^+$ are restrictions of those on $\Catn{n}$ (\lk{construction.8.5.7}{Construction\nobreakspace 8.5.7\null }), and the contractibility identifies $(-)^{\opd{m}}\circ J_{m-1}^m\simeq J_{m-1}^m$ (\lk{section*.934}{Lemma\nobreakspace 8.5.8\null \nobreakspace\textup{{\textup  {(iv)}}\null }}).

\begin{lemma}[Occurrence fibres at inert images of atoms are contractible]
\label{lem:actnec-atomic-occurrence-fibres}
Let $n\geq1$, let $A\in\Mol_n^+$ lie in the essential image of the fully faithful functor $\Atom_n\hookrightarrow(\Mol_n^+)^{\Inert}$ (\lk{proposition.7.2.38}{Proposition\nobreakspace 7.2.38\null }), let $Y\in\Mol_n^+$, and let $\tau\colon\rho_n A\inertto\rho_n Y$ be an inert functor in $\Catn{n}$.
Then $\fib_{\tau\circ p_A}(\mu_Y)\simeq\ast$ (\lk{definition.7.1.21}{Definition\nobreakspace 7.1.21\null }).
\end{lemma}
\begin{proof}[prf:actnec-atomic-occurrence-fibres]
By hypothesis, $A$ is an identity-extended $k$-atom for some $0\leq k\leq n$ with active mark $p_A\simeq(\walkingid^{n-k})^*a_A$ (\lk{convention.7.2.37}{Convention\nobreakspace 7.2.37\null }).
Let $u_A\in\Gen_k(A)$ be the top generator, so that $\gamma(u_A)\simeq a_A$ (\lk{definition.3.3.1}{Definition\nobreakspace 3.3.1\null }).
Because $\tau\colon\rho_n A\inertto\rho_n Y$ is inert, it realizes a computad map $g\colon\Gen(A)\to\Gen(Y)$ (\lk{theorem.2.6.2}{Theorem\nobreakspace 2.6.2\null }).
Put $e=\Gen_k(g)(u_A)\in\Gen_k(Y)$.
Naturality of $\gamma$ (\lk{definition.2.1.8}{Definition\nobreakspace 2.1.8\null }) gives $\tau\circ a_A\simeq\gamma(e)$.
Hence $\tau\circ p_A\simeq(\walkingid^{n-k})^*\gamma(e)$, and \lk{theorem.7.2.35}{Theorem\nobreakspace 7.2.35\null } gives $\fib_{\tau\circ p_A}(\mu_Y)\simeq\ast$.
\end{proof}

\begin{notation}[Coskeleton and simplicial cotensor of category objects]
\label{not:actnec-simplicial-cotensor}
Write $\cosk_0\colon\CatInf\to\Fun(\Delta^{\op},\CatInf)$ for the right adjoint to $\ev_{[0]}$ (\cite[{dual of Corollary~7.3.6.3, \href{https://kerodon.net/tag/030B}{Tag\nobreakspace 030B}}]{Lur18}).
For every $\mathcal Y_\bullet\in\Fun(\Delta^{\op},\CatInf)$ and every simplicial set $K$ with category of simplices $\Delta_{/K}$, put
\[
  \mathcal Y(K)=\lim_{([r],\sigma)\in(\Delta_{/K})^{\op}}\mathcal Y_r\in\CatInf.
\]
For every $\mathcal Y_\bullet\in\Cat(\CatInf)$, define the \emph{simplicial cotensor} $\mathcal Y_\bullet^{\Delta^1}\in\Fun(\Delta^{\op},\CatInf)$ in degree $b\geq0$ by $(\mathcal Y_\bullet^{\Delta^1})_b=\mathcal Y(\Delta^b\times\Delta^1)$, characterized by
\[
  \Map_{\Fun(\Delta^{\op},\CatInf)}(\Delta^1\times X_\bullet,\mathcal Y_\bullet)
  \;\simeq\;
  \Map_{\Fun(\Delta^{\op},\CatInf)}(X_\bullet,\mathcal Y_\bullet^{\Delta^1}),
\]
where $\Delta^1$ is regarded as levelwise discrete.
\end{notation}

\begin{lemma}[Coskeleta and $\Delta^1$-cotensors of category objects are category objects]
\label{lem:actnec-cotensor-category-objects}
With \lk{notation.8.5.2}{Notation\nobreakspace 8.5.2\null }, for every $\cC\in\CatInf$ and every $\mathcal Y_\bullet\in\Cat(\CatInf)$, both $\cosk_0(\cC)$ and $\mathcal Y_\bullet^{\Delta^1}$ belong to $\Cat(\CatInf)$.
\end{lemma}
\begin{proof}[prf:actnec-cotensor-category-objects]
For every $\cC\in\CatInf$ and $b\geq0$, $\cosk_0(\cC)_b\simeq\cC^{b+1}$ satisfies the Segal condition, so $\cosk_0(\cC)\in\Cat(\CatInf)$.
For $\mathcal Y_\bullet\in\Cat(\CatInf)$ and $b\geq2$, the spine inclusion $I[b]\hookrightarrow\Delta^b$ is inner anodyne (\cite[{Lemma~1.21}]{JT07}), so $I[b]\times\Delta^1\hookrightarrow\Delta^b\times\Delta^1$ is inner anodyne (\cite[{Lemma~1.5.7.5, \href{https://kerodon.net/tag/00J8}{Tag\nobreakspace 00J8}}]{Lur18}).
The class of monomorphisms of simplicial sets inverted by $\mathcal Y(-)$ is saturated, satisfies right cancellation, and contains every spine inclusion $I[m]\hookrightarrow\Delta^m$ ($m\geq2$), hence contains all inner anodyne maps (\cite[{Lemma~3.5}]{JT07}).
Therefore
\[
  (\mathcal Y_\bullet^{\Delta^1})_b
  =\mathcal Y(\Delta^b\times\Delta^1)
  \xrightarrow{\ \simeq\ }
  \mathcal Y(I[b]\times\Delta^1)
  \;\simeq\;
  (\mathcal Y_\bullet^{\Delta^1})_1\mathop{\times}_{(\mathcal Y_\bullet^{\Delta^1})_0}\cdots\mathop{\times}_{(\mathcal Y_\bullet^{\Delta^1})_0}(\mathcal Y_\bullet^{\Delta^1})_1,
\]
so $\mathcal Y_\bullet^{\Delta^1}\in\Cat(\CatInf)$.
\end{proof}

\begin{lemma}[A functor over a base between left fibrations is a left fibration]
\label{lem:actnec-left-fibration-test}
Let $p\colon\cE\to\cB$ and $q\colon\cE'\to\cB$ be left fibrations in $\CatInf$, and let $f\colon\cE\to\cE'$ be a functor with $q\circ f\simeq p$.
Then $f\colon\cE\to\cE'$ is a left fibration.
In particular, for every left fibration $p\colon\cE\to\cB$, the diagonal $\diag\colon\cE\to\cE\times_\cB\cE$ is a left fibration.
\end{lemma}
\begin{proof}[prf:actnec-left-fibration-test]
For every $x\in\cE$, \lk{lemma.A.1.1}{Lemma\nobreakspace A.1.1\null } applied to $\{0\}\hookrightarrow\Delta^1$ shows that $p$ and $q$ induce equivalences on fixed-source arrow spaces
\[
  \operatorname{Ar}^{\simeq}(\cE)_x\xrightarrow{\ f_*\ }\operatorname{Ar}^{\simeq}(\cE')_{f(x)}\xrightarrow{\ \simeq\ }\operatorname{Ar}^{\simeq}(\cB)_{p(x)}.
\]
By two-out-of-three, $f_*$ is an equivalence for every $x\in\cE$, so $f$ is a left fibration by \lk{section*.645}{Lemma\nobreakspace 7.1.17\null \nobreakspace\textup{{\textup  {(i)}}\null }}.
For the diagonal, apply this to $\pr_1\colon\cE\times_\cB\cE\to\cE$ and $\id_\cE\colon\cE\to\cE$, noting $\pr_1\circ\diag=\id_\cE$.
\end{proof}

\begin{theorem}[Inert transformations lift uniquely along $\rho_n$]
\label{thm:actnec-inert-lifting}
Let $p,n\geq0$ and $a_1,\ldots,a_p\geq0$, and put $\cD=\prod_{k=1}^p\Mol_{a_k}^+$ (so $\cD=\ast$ when $p=0$).
Call $(A_1,\ldots,A_p)\in\cD$ an \emph{atomic tuple} if each $A_k$ is an $a_k$-atom (for $p=0$, the unique object).
Let $\phi_0^+,\phi_1^+\colon\cD\to\Mol_n^+$ be functors preserving active and inert morphisms in each variable, and put $\phi_0=\rho_n\circ\phi_0^+$ and $\phi_1=\rho_n\circ\phi_1^+$ in $\Fun(\cD,\Catn{n})$ (\lk{notation.8.1.1}{Notation\nobreakspace 8.1.1\null }, \lk{convention.7.1.47}{Convention\nobreakspace 7.1.47\null }).
Assume that for every atomic tuple $A\in\cD$, the object $\phi_0^+(A)\in\Mol_n^+$ lies in the essential image of the fully faithful functor $\Atom_n\hookrightarrow(\Mol_n^+)^{\Inert}$ of \lk{proposition.7.2.38}{Proposition\nobreakspace 7.2.38\null }.
Then for every objectwise-inert natural transformation $\bar\tau\colon\phi_0\Rightarrow\phi_1$ in $\Fun(\cD,\Catn{n})$, the homotopy fibre
\[
  \mathcal F_{\bar\tau}
  =\fib_{\bar\tau}\Bigl(
    \rho_{n*}\colon
    \Map_{\Fun(\cD,\Mol_n^+)}(\phi_0^+,\phi_1^+)
    \longrightarrow
    \Map_{\Fun(\cD,\Catn{n})}(\phi_0,\phi_1)
  \Bigr)
\]
is contractible.
In particular ($p=1$, $a_1=i$), this holds for functors $\phi_0^+,\phi_1^+\colon\Mol_i^+\to\Mol_n^+$ preserving active and inert morphisms such that $\phi_0^+$ carries every $i$-atom into $\Atom_n$.
\end{theorem}
\needspace{5\baselineskip}
\begin{proof}[prf:actnec-inert-lifting]
If $n=0$, then $\Mol_0^+\simeq\{\bullet\}$ (\lk{convention.7.1.47}{Convention\nobreakspace 7.1.47\null }, \lk{lemma.3.1.18}{Lemma\nobreakspace 3.1.18\null }) and $\Catn{0}\simeq\Spa$ with $\rho_0(\bullet)=c_0=\ast$ (\lk{section*.61}{Proposition\nobreakspace 1.1.28\null \nobreakspace\textup{{\textup  {(ii)}}\null }}).
Hence $\Fun(\cD,\Mol_0^+)\simeq\ast$ and $\phi_0\simeq\const_\ast\simeq\phi_1$, so $\mathcal F_{\bar\tau}\simeq\ast$.

Assume $n\geq1$.
Since $\Mol_0^+=\Mol_0\simeq\{c_0\}$ with $c_0$ a $0$-atom (\lk{convention.7.1.47}{Convention\nobreakspace 7.1.47\null }, \lk{lemma.3.1.18}{Lemma\nobreakspace 3.1.18\null }, \lk{definition.3.3.1}{Definition\nobreakspace 3.3.1\null }), deleting the factors with $a_k=0$ changes neither $\cD$ up to equivalence, nor its atomic tuples, nor the hypotheses; so we may assume $a_1,\ldots,a_p\geq1$.
If $p=0$, put $A_0=\phi_0^+(\ast)$ and $Y_1=\phi_1^+(\ast)$.
Evaluation at $\ast$ and the cartesian square of \lk{proposition.7.1.45}{Proposition\nobreakspace 7.1.45\null } yield
\[
  \mathcal F_{\bar\tau}
  \;\simeq\;
  \fib_{\bar\tau_{\ast}}\Bigl(
    \rho_n\colon\Map_{\Mol_n^+}(A_0,Y_1)\longrightarrow\Map_{\Catn{n}}(\rho_n A_0,\rho_n Y_1)
  \Bigr)
  \;\simeq\;
  \fib_{\bar\tau_{\ast}\circ p_{A_0}}\bigl(\mu_{Y_1}\bigr),
\]
which is contractible by \lk{lemma.8.5.1}{Lemma\nobreakspace 8.5.1\null }.

Assume from now on that $p\geq1$, $a_1,\ldots,a_p\geq1$ and $n\geq1$, and work in the shifted universe pair $(\mathcal U_1,\mathcal U_2)$ of \lk{convention.1.1.1}{Convention\nobreakspace 1.1.1\null } so that $\Catn{n}$ is a small object of $\CatInf$.
Equip $\cD$ with the product orthogonal factorization system $(\Act_{\cD},\Inert_{\cD})=(\prod_{k=1}^p\Act,\prod_{k=1}^p\Inert)$.
A morphism of $\Act_{\cD}$ (resp.\ $\Inert_{\cD}$) is a composite of morphisms of $\Act$ (resp.\ $\Inert$) in one variable and identities in the others, and the classes $\Act$ and $\Inert$ of $\Mol_n^+$ are closed under composition (\lk{theorem.7.1.41}{Theorem\nobreakspace 7.1.41\null }).
Hence $\phi_0^+,\phi_1^+$ are morphisms $(\cD,\Act_{\cD},\Inert_{\cD})\to(\Mol_n^+,\Act,\Inert)$ in $\CatInf^{\mathrm{OFS}}$.
We identify $\mathcal F_{\bar\tau}$ with the space of sections of a category object $p_\bullet^{\mathrm{in}}\colon\mathcal Q_\bullet^{\mathrm{in}}\to\mathbb D_\bullet^{(\mathbf a)}$ (Step~1), prove initiality of the zigzags $\mathcal H_b$ with invertible first frames (Step~2), show that the non-unital sections form a contractible space by induction on the simplicial degree (Steps~3--4), and show that the unique non-unital section is quasi-unital (Step~5).
For $m\geq1$ write $\mathbb D_\bullet^{(m)}=\Nest_m\simeq\operatorname{Sq}(\Mol_m^+,\Act,\Inert)_\bullet$ in $\Cat(\CatInf)$ (\lk{definition.7.1.27}{Definition\nobreakspace 7.1.27\null }, \lk{lemma.7.1.29}{Lemma\nobreakspace 7.1.29\null }, \lk{corollary.7.1.46}{Corollary\nobreakspace 7.1.46\null }).
A grid in a product is a tuple of grids that satisfy the edge conditions in each factor, so $\operatorname{Sq}$ preserves products (\lk{definition.7.1.38}{Definition\nobreakspace 7.1.38\null }) and
\[
  \mathbb D_\bullet^{(\mathbf a)}
  :=\operatorname{Sq}(\cD,\Act_{\cD},\Inert_{\cD})_\bullet
  \;\simeq\;\prod_{k=1}^p\mathbb D_\bullet^{(a_k)}.
\]

\emph{Step~1: reduction to sections of $p_\bullet^{\mathrm{in}}\colon\mathcal Q_\bullet^{\mathrm{in}}\to\mathbb D_\bullet^{(\mathbf a)}$.}
Equip $\Delta^1=[1]$ with the orthogonal factorization system $(\mathrm{eq},\mathrm{all})$ whose left class consists of equivalences and whose right class consists of all morphisms, and equip $\Delta^1\times\cD$ with the product system $(\mathrm{eq}\times\Act_{\cD},\mathrm{all}\times\Inert_{\cD})$.
Let $H_{\bar\tau}\colon\Delta^1\times\cD\to\Catn{n}$ be the functor classifying $\bar\tau\colon\phi_0\Rightarrow\phi_1$.
Because $\phi_0^+,\phi_1^+$ preserve the factorization classes, $\rho_n$ preserves active and inert morphisms (\lk{construction.7.1.44}{Construction\nobreakspace 7.1.44\null }), and $\bar\tau$ is objectwise inert, closure of $\Inert$ under composition (\lk{section*.84}{Proposition\nobreakspace 1.2.15\null \nobreakspace\textup{{\textup  {(ii)}}\null }}) shows that $H_{\bar\tau}$ is a morphism in $\CatInf^{\mathrm{OFS}}$ from $(\Delta^1\times\cD,\mathrm{eq}\times\Act_{\cD},\mathrm{all}\times\Inert_{\cD})$ to $(\Catn{n},\Act,\Inert)$ (\lk{notation.7.1.36}{Notation\nobreakspace 7.1.36\null }).
Consider the commutative square of spaces
\[
  \dg{115}{272.77576pt}{28.13847pt}{28.13847pt}
\]
where
\begin{equations*}[rL]
  P^{\mathrm{OFS}}
  &=\Map_{\CatInf^{\mathrm{OFS}}}(\cD,\Mol_n^+)^2\\
  &\qquad\mathop{\times}_{\Map_{\CatInf^{\mathrm{OFS}}}(\cD,\Catn{n})^2}
    \Map_{\CatInf^{\mathrm{OFS}}}(\Delta^1\times\cD,\Catn{n}),\\
  P
  &=\Map_{\CatInf}(\cD,\Mol_n^+)^2
    \mathop{\times}_{\Map_{\CatInf}(\cD,\Catn{n})^2}
    \Map_{\CatInf}(\Delta^1\times\cD,\Catn{n}).
\end{equations*}
Both horizontal arrows are monomorphisms onto unions of connected components.
If $H\colon\Delta^1\times\cD\to\Mol_n^+$ maps into $P^{\mathrm{OFS}}$, then $\rho_n\circ H$ carries $\mathrm{eq}\times\Act_{\cD}$ into $\Act$ and $\mathrm{all}\times\Inert_{\cD}$ into $\Inert$; by \lk{lemma.8.1.9}{Lemma\nobreakspace 8.1.9\null }, $H$ lies in $\Map_{\CatInf^{\mathrm{OFS}}}(\Delta^1\times\cD,\Mol_n^+)$.
Hence the square is cartesian, and taking vertical fibres over $(\phi_0^+,\phi_1^+,H_{\bar\tau})$ identifies $\mathcal F_{\bar\tau}$ with the vertical fibre of the left-hand map over $(\phi_0^+,\phi_1^+,H_{\bar\tau})$.

In $\mathsf{DblCat}^{\mathrm{OF}}_\infty\hookrightarrow\Cat(\CatInf)$, for all $a,b\geq0$ the space $\operatorname{Sq}([1],\mathrm{eq},\mathrm{all})[a,b]$ is the union of components of $\Map([a]\times[b],[1])$ sending horizontal edges to equivalences in $[1]$ (\lk{definition.7.1.38}{Definition\nobreakspace 7.1.38\null }).
Every such map factors uniquely through the projection $[a]\times[b]\to[b]$, so this space is $(\Delta^1)_b$.
Thus $\operatorname{Sq}([1],\mathrm{eq},\mathrm{all})_\bullet\simeq\Delta^1$, and since $\operatorname{Sq}$ preserves products,
\[
  \operatorname{Sq}\bigl(\Delta^1\times\cD,\mathrm{eq}\times\Act_{\cD},\mathrm{all}\times\Inert_{\cD}\bigr)_\bullet
  \;\simeq\;
  \Delta^1\times\mathbb D_\bullet^{(\mathbf a)}.
\]
Set $\mathbb S_\bullet^{(n)}=\operatorname{Sq}(\Catn{n},\Act,\Inert)_\bullet$ and define $\mathbb E_\bullet^{\Catn{n}}\in\Fun(\Delta^{\op},\CatInf)$ by $\mathbb E_b^{\Catn{n}}=\Fun([b],\Catn{n})$.
Since $I[b]\hookrightarrow\Delta^b$ is inner anodyne for every $b\geq2$ (\cite[{Lemma~1.21}]{JT07}), $\mathbb E_\bullet^{\Catn{n}}\in\Cat(\CatInf)$, and $\mathbb S_\bullet^{(n)}\hookrightarrow\mathbb E_\bullet^{\Catn{n}}$ is a monomorphism in $\Cat(\CatInf)$.
Write $\Phi_0=\operatorname{Sq}(\phi_0^+)$ and $\Phi_1=\operatorname{Sq}(\phi_1^+)\colon\mathbb D_\bullet^{(\mathbf a)}\to\mathbb D_\bullet^{(n)}$, let $r_\bullet^{(n)}\colon\mathbb D_\bullet^{(n)}\to\mathbb S_\bullet^{(n)}\hookrightarrow\mathbb E_\bullet^{\Catn{n}}$ be the composite induced by $\operatorname{Sq}(\rho_n)$, and let $\bar\tau_\bullet\colon\Delta^1\times\mathbb D_\bullet^{(\mathbf a)}\to\mathbb E_\bullet^{\Catn{n}}$ be the composite induced by $\operatorname{Sq}(H_{\bar\tau})$.
Because $\operatorname{Sq}\colon\CatInf^{\mathrm{OFS}}\xrightarrow{\simeq}\mathsf{DblCat}^{\mathrm{OF}}_\infty$ is an equivalence (\lk{proposition.A.2.3}{Proposition\nobreakspace A.2.3\null }), $\mathsf{DblCat}^{\mathrm{OF}}_\infty\hookrightarrow\Cat(\CatInf)$ is full (\lk{definition.7.1.37}{Definition\nobreakspace 7.1.37\null }), and postcomposition with the monomorphism $\mathbb S_\bullet^{(n)}\hookrightarrow\mathbb E_\bullet^{\Catn{n}}$ is a monomorphism on mapping spaces and on vertical fibres over $(r_\bullet^{(n)}\Phi_0,r_\bullet^{(n)}\Phi_1)$, we obtain
\[
  \mathcal F_{\bar\tau}
  \;\simeq\;
  \fib_{(\Phi_0,\Phi_1,\bar\tau_\bullet)}\Bigl(
    \Map_{\Cat(\CatInf)}(\Delta^1\times\mathbb D_\bullet^{(\mathbf a)},\mathbb D_\bullet^{(n)})
    \longrightarrow
    P_{\mathbb E}
  \Bigr),
\]
where
\[
  P_{\mathbb E}
  =\Map_{\Cat(\CatInf)}(\mathbb D_\bullet^{(\mathbf a)},\mathbb D_\bullet^{(n)})^2
  \mathop{\times}_{\Map_{\Cat(\CatInf)}(\mathbb D_\bullet^{(\mathbf a)},\mathbb E_\bullet^{\Catn{n}})^2}
  \Map_{\Cat(\CatInf)}(\Delta^1\times\mathbb D_\bullet^{(\mathbf a)},\mathbb E_\bullet^{\Catn{n}}).
\]

Let $q\colon(\Catn{n})_{c_n/}\to\Catn{n}$ be the forgetful functor.
By \lk{lemma.8.5.3}{Lemma\nobreakspace 8.5.3\null }, $\cosk_0((\Catn{n})_{c_n/})$ and $\cosk_0(\Catn{n})$ lie in $\Cat(\CatInf)$.
Define $\mathbb M_\bullet^{(n)}\in\Cat(\CatInf)$ by the pullback square in $\Cat(\CatInf)$
\[
  \dg{116}{180.94595pt}{30.54436pt}{30.54436pt}
\]
with canonical lift $\tilde r_\bullet^{(n)}\colon\mathbb D_\bullet^{(n)}\to\mathbb M_\bullet^{(n)}$ of $r_\bullet^{(n)}$ recording the active marks $p_{X_j}\colon c_n\actto X_j$.
Because $(\partial\Delta^1\times\mathbb D_\bullet^{(\mathbf a)})_0=\{0,1\}\times\mathbb D_0^{(\mathbf a)}=(\Delta^1\times\mathbb D_\bullet^{(\mathbf a)})_0$, the adjunction $\ev_{[0]}\dashv\cosk_0$ shows that for every $\cC\in\CatInf$ the restriction
\[
  (\ev_0,\ev_1)\colon
  \Map_{\Cat(\CatInf)}\bigl(\Delta^1\times\mathbb D_\bullet^{(\mathbf a)},\cosk_0(\cC)\bigr)
  \xrightarrow{\ \simeq\ }
  \Map_{\Cat(\CatInf)}\bigl(\mathbb D_\bullet^{(\mathbf a)},\cosk_0(\cC)\bigr)^2
\]
is an equivalence.
Applying $\Map_{\Cat(\CatInf)}(\Delta^1\times\mathbb D_\bullet^{(\mathbf a)},-)$ and $\Map_{\Cat(\CatInf)}(\mathbb D_\bullet^{(\mathbf a)},-)^2$ to the defining pullback of $\mathbb M_\bullet^{(n)}$ yields a cartesian square
\[
  \dg{117}{333.75946pt}{31.18318pt}{32.33456pt}
\]
Consequently, $(\tilde r_\bullet^{(n)}\Phi_0,\tilde r_\bullet^{(n)}\Phi_1,\bar\tau_\bullet)$ lifts contractibly uniquely to a morphism $\tilde\tau_\bullet\colon\Delta^1\times\mathbb D_\bullet^{(\mathbf a)}\to\mathbb M_\bullet^{(n)}$ over $\bar\tau_\bullet$, and pasting replaces $\mathbb E_\bullet^{\Catn{n}}$ by $\mathbb M_\bullet^{(n)}$ in the fibre presentation of $\mathcal F_{\bar\tau}$.

By \lk{lemma.8.5.3}{Lemma\nobreakspace 8.5.3\null }, $(\mathbb D_\bullet^{(n)})^{\Delta^1}$ and $(\mathbb M_\bullet^{(n)})^{\Delta^1}$ lie in $\Cat(\CatInf)$.
Let $\tilde\tau_\bullet^{\mathrm{adj}}\colon\mathbb D_\bullet^{(\mathbf a)}\to(\mathbb M_\bullet^{(n)})^{\Delta^1}$ be the adjunct of $\tilde\tau_\bullet$, and form the pullback $p_\bullet^{\mathrm{in}}\colon\mathcal Q_\bullet^{\mathrm{in}}\to\mathbb D_\bullet^{(\mathbf a)}$ in $\Cat(\CatInf)$:
\[
  \dg{118}{193.40314pt}{30.87215pt}{32.07901pt}
\]
By the adjunction $\Delta^1\times(-)\dashv(-)^{\Delta^1}$ and the pullback universal property,
\[
  \mathcal F_{\bar\tau}\;\simeq\;\Sect_{\Cat(\CatInf)}(p_\bullet^{\mathrm{in}}).
\]

\emph{Step~2: zigzags with invertible first frame are initial in $\mathbb D_b^{(\mathbf a)}$.}
For each $b\geq1$ and $1\leq k\leq p$, under the zigzag presentation of $\mathbb D_b^{(a_k)}$ (\lk{section*.670}{Lemma\nobreakspace 7.1.29\null \nobreakspace\textup{{\textup  {(ii)}}\null }}), let $\mathcal H_b^{(a_k)}\subseteq\mathbb D_b^{(a_k)}$ be the full subcategory spanned by zigzags whose first frame $t_0\colon A_0\to X_0$ is an equivalence (so $X_0\simeq A_0$ is an $a_k$-atom), and let $\iota_b\colon\mathcal H_b=\prod_{k=1}^p\mathcal H_b^{(a_k)}\hookrightarrow\mathbb D_b^{(\mathbf a)}$ be the product inclusion.
Replacing $X_0\xleftarrow{t_0}A_0$ by $A_0\xleftarrow{\id_{A_0}}A_0$ in each coordinate defines a functor $R_b\colon\mathbb D_b^{(\mathbf a)}\to\mathcal H_b$, and the frames $t_0$ define a natural transformation $\iota_bR_b\Rightarrow\id$.
We show that it is the counit of an adjunction $\iota_b\dashv R_b$.
Let $Z'\in\mathcal H_b$ have first frames $t_0'\colon A_0'\xrightarrow{\simeq}X_0'$, and let $Z\in\mathbb D_b^{(\mathbf a)}$.
Fix a morphism from $Z'$ to $Z$ on the zigzags with the first vertices $X_0'$ and $X_0$ deleted.
In each coordinate, an extension to $\iota_bZ'\to Z$ consists of a functor $f_{X_0}\colon X_0'\to X_0$ and a homotopy $f_{X_0}\circ t_0'\simeq t_0\circ f_{A_0}$, because the condition on generating cells concerns only the vertices $A_l$.
The space of these extensions is contractible, because $t_0'$ is an equivalence.
The same holds for the extensions to $Z'\to R_bZ$, with $\id_{A_0}$ in place of $t_0$.
Hence $\Map(Z',R_bZ)\to\Map(\iota_bZ',Z)$ is an equivalence.
It follows that $\iota_b$ is initial (\lk{section*.3053}{Proposition\nobreakspace A.1.3\null \nobreakspace\textup{{\textup  {(ii)}}\null }}) and gives $\lim_{\mathbb D_b^{(\mathbf a)}}F\xrightarrow{\simeq}\lim_{\mathcal H_b}(F\circ\iota_b)$ for every functor $F\colon\mathbb D_b^{(\mathbf a)}\to\Spa$.
Moreover, for every $b\geq2$, $d^1\colon[b-1]\to[b]$ fixes $0$, so $d_1\colon\mathbb D_b^{(\mathbf a)}\to\mathbb D_{b-1}^{(\mathbf a)}$ leaves the first frames unchanged and carries $\mathcal H_b$ into $\mathcal H_{b-1}$.

\emph{Step~3: $\Sect_{\leq0}\simeq\ast$.}
In degree $b=0$, we have $(\mathbb D_\bullet^{(n)})^{\Delta^1}_0=\mathbb D_1^{(n)}$ and $(\mathbb M_\bullet^{(n)})^{\Delta^1}_0=\mathbb M_1^{(n)}$, with $\ev_0=d_1$, $\ev_1=d_0$, and $(\tilde r_\bullet^{(n)})^{\Delta^1}_0=\tilde r_1^{(n)}$.
By left cancellation of active functors (\lk{section*.86}{Proposition\nobreakspace 1.2.15\null \nobreakspace\textup{{\textup  {(iv)}}\null }}), $\tilde r_0^{(n)}\colon\mathbb D_0^{(n)}=\Mol_n\hookrightarrow(\Catn{n})_{c_n/}=\mathbb M_0^{(n)}$ is fully faithful, so $\mathbb D_0^{(n)}\times\mathbb D_0^{(n)}\times_{\mathbb M_0^{(n)}\times\mathbb M_0^{(n)}}\mathbb M_1^{(n)}$ embeds as a full subcategory of $\mathbb M_1^{(n)}$.
Let $\mathbb M_1^{(n),\,\mathrm{act,in}}|_{\Mol_n}\hookrightarrow\mathbb M_1^{(n)}$ be its further full subcategory on inert arrows $j\colon X\inertto Y$ between objects $(X,p_X),(Y,p_Y)\in\Mol_n$, and set
\[
  \mathcal U_0^{(n)}
  =\Mol_n\mathop{\times}_{\mathbb M_0^{(n)},\,\pr_1}\Bigl((\Catn{n})_{c_n/}\mathop{\times}_{\Catn{n}}(\Catn{n})_{c_n/}\Bigr).
\]
Active--inert factorization in $\Catn{n}$ (\lk{proposition.1.2.15}{Proposition\nobreakspace 1.2.15\null }, \lk{section*.88}{Proposition\nobreakspace 1.2.15\null \nobreakspace\textup{{\textup  {(vi)}}\null }}), together with \lk{corollary.2.6.8}{Corollary\nobreakspace 2.6.8\null }, yields an equivalence
\[
  \mathbb M_1^{(n),\,\mathrm{act,in}}\big|_{\Mol_n}\xrightarrow{\ \simeq\ }\mathcal U_0^{(n)},
  \qquad
  \bigl((X,p_X),(Y,p_Y),j\bigr)\longmapsto\bigl((Y,p_Y),(Y,j\circ p_X)\bigr).
\]
The projection $\pr_1\colon\mathcal U_0^{(n)}\to\Mol_n$ is a left fibration classifying $Y\mapsto\Map_{\Catn{n}}(c_n,Y)$ (\cite[{Proposition~4.3.6.1, \href{https://kerodon.net/tag/018F}{Tag\nobreakspace 018F}}]{Lur18}).
Write $\ell_1=d_0\colon\mathbb D_1^{(n)}\to\Mol_n$.
This functor is substitution (\lk{lemma.7.1.30}{Lemma\nobreakspace 7.1.30\null }), so it is a left fibration (\lk{theorem.7.1.20}{Theorem\nobreakspace 7.1.20\null }) with fibre $\Occ(Y)$ over $Y$ (\lk{definition.7.1.21}{Definition\nobreakspace 7.1.21\null }).
The functor $\tilde r_1^{(n)}\colon\mathbb D_1^{(n)}\to\mathbb M_1^{(n)}$ factors through the full subcategory $\mathcal U_0^{(n)}\hookrightarrow\mathbb M_1^{(n)}$ via a functor $q_1^{(n)}\colon\mathbb D_1^{(n)}\to\mathcal U_0^{(n)}$ satisfying $\pr_1\circ q_1^{(n)}\simeq\ell_1$, whose fibre over $Y\in\Mol_n$ is $\mu_Y\colon\Occ(Y)\to\Map_{\Catn{n}}(c_n,Y)$ (\lk{definition.7.1.21}{Definition\nobreakspace 7.1.21\null }).
By \lk{lemma.8.5.4}{Lemma\nobreakspace 8.5.4\null }, $q_1^{(n)}\colon\mathbb D_1^{(n)}\to\mathcal U_0^{(n)}$ is a left fibration.

Because $\bar\tau$ is objectwise inert, $(\Phi_{0,0},\Phi_{1,0},\tilde\tau_0^{\mathrm{adj}})$ also factors through $\mathcal U_0^{(n)}\hookrightarrow\mathbb M_1^{(n)}$ via
\[
  \psi_0\colon\mathbb D_0^{(\mathbf a)}\longrightarrow\mathcal U_0^{(n)},
  \qquad
  X\longmapsto\bigl(\phi_1^+(X),\,\bar\tau_X\circ p_{\phi_0^+(X)}\bigr).
\]
Hence $p_0^{\mathrm{in}}\colon\mathcal Q_0^{\mathrm{in}}\to\mathbb D_0^{(\mathbf a)}$ is the pullback of the left fibration $q_1^{(n)}$ along $\psi_0$, so $p_0^{\mathrm{in}}$ is a left fibration with fibre
\[
  (\mathcal Q_0^{\mathrm{in}})_X\;\simeq\;\fib_{\bar\tau_X\circ p_{\phi_0^+(X)}}\bigl(\mu_{\phi_1^+(X)}\bigr)
\]
over $X\in\mathbb D_0^{(\mathbf a)}$.
For every atomic tuple $A\in\mathbb D_0^{(\mathbf a)}$, \lk{lemma.8.5.1}{Lemma\nobreakspace 8.5.1\null } gives $(\mathcal Q_0^{\mathrm{in}})_A\simeq\ast$.
Let $\mathbf c=(c_{a_1},\ldots,c_{a_p})$ in $\mathbb D_0^{(\mathbf a)}=\prod_{k=1}^p\Mol_{a_k}$ (\lk{lemma.7.1.30}{Lemma\nobreakspace 7.1.30\null }).
Each $c_{a_k}$ with its identity mark is an $a_k$-atom (\lk{definition.3.3.1}{Definition\nobreakspace 3.3.1\null }) and is initial in $\Mol_{a_k}$ (\lk{definition.3.1.1}{Definition\nobreakspace 3.1.1\null }).
Thus $\mathbf c$ is an atomic tuple and an initial object, so straightening of left fibrations (\cite[{Proposition~7.4.1.6, \href{https://kerodon.net/tag/05QS}{Tag\nobreakspace 05QS}}]{Lur18}) and \cite[{Theorem~7.2.3.1, \href{https://kerodon.net/tag/02NY}{Tag\nobreakspace 02NY}}]{Lur18} give
\[
  \Sect_{\leq0}
  =\Sect_{\CatInf}(p_0^{\mathrm{in}})
  \;\simeq\;\lim_{X\in\mathbb D_0^{(\mathbf a)}}(\mathcal Q_0^{\mathrm{in}})_X
  \;\simeq\;(\mathcal Q_0^{\mathrm{in}})_{\mathbf c}
  \;\simeq\;\ast.
\]

\emph{Step~4: contractibility of the non-unital section space $\Sect_{\Cat_{\mathrm{nu}}(\CatInf)}(p_\bullet^{\mathrm{in}})$.}
For every $b\geq0$, set $\Sect_{\leq b}=\Sect_{\Fun(\Delta_{\inj,\leq b}^{\op},\CatInf)}(p_\bullet^{\mathrm{in}})$.
Let $m\geq1$, and let $K$ be $I[m]$ (\lk{definition.2.2.2}{Definition\nobreakspace 2.2.2\null }), $\Lambda_1^m$ or $\partial\Delta^m$.
Faces of nondegenerate simplices of $K$ are nondegenerate, so these simplices form a semisimplicial set $K_{\mathrm{nd}}$.
Its left Kan extension to $\Delta^{\op}$ is $K$, because every simplex of $K$ is a unique degeneration of a nondegenerate one.
By adjunction, for every $X_\bullet\in\Cat(\CatInf)$ the limit of $X_\bullet|_{\Delta_{\inj}^{\op}}$ weighted by $K_{\mathrm{nd}}$ is $X(K)$.

For every $m\geq1$ and every $X_\bullet\in\Cat(\CatInf)$, write $M_m(X_\bullet)=X(\partial\Delta^m)$ for the matching object with matching map $m_m^X\colon X_m\to M_m(X_\bullet)$, put $U_m=\mathbb D_m^{(\mathbf a)}\times_{M_m(\mathbb D_\bullet^{(\mathbf a)})}M_m(\mathcal Q_\bullet^{\mathrm{in}})$, and write $\pi_m=(p_m^{\mathrm{in}},m_m^{\mathcal Q^{\mathrm{in}}})\colon\mathcal Q_m^{\mathrm{in}}\to U_m$.
Given $s_{\leq m-1}\in\Sect_{\leq m-1}$, define $\widetilde\sigma_m=(\id_{\mathbb D_m^{(\mathbf a)}},M_m(s_{\leq m-1})\circ m_m^{\mathbb D^{(\mathbf a)}})\colon\mathbb D_m^{(\mathbf a)}\to U_m$ and form the pullback
\[
  \mathcal F_m^{\mathrm{in}}
  =\mathbb D_m^{(\mathbf a)}\mathop{\times}_{\widetilde\sigma_m,\,U_m,\,\pi_m}\mathcal Q_m^{\mathrm{in}}
  \xrightarrow{\ f_m^{\mathrm{in}}\ }\mathbb D_m^{(\mathbf a)},
\]
so that the fibre of $\Sect_{\leq m}\to\Sect_{\leq m-1}$ over $s_{\leq m-1}$ is $\Sect_{\CatInf}(f_m^{\mathrm{in}})$.
\begin{enumerate}[label=\textup{(\alph*)}]
  \item
  \emph{Degree $b=1$.}
  Fix $s_0\in\Sect_{\leq0}$, and write $\sigma_0\colon\mathbb D_0^{(\mathbf a)}\xrightarrow{s_0}\mathcal Q_0^{\mathrm{in}}\to\mathbb D_1^{(n)}$ for its composite into $\mathbb D_1^{(n)}$.
  In $\Delta^1\times\Delta^1$, label vertices $(u,v)\in[1]\times[1]$ with $u$ in the $\mathbb D_\bullet^{(\mathbf a)}$-direction and $v$ in the $\Delta^1$-direction, and decompose $\Delta^1\times\Delta^1=\Delta^2_+\amalg_{\Delta^1_{\mathrm{diag}}}\Delta^2_-$ along $\Delta^1_{\mathrm{diag}}=\{(0,0)\to(1,1)\}$, where $\Delta^2_+=\{(0,0)\to(0,1)\to(1,1)\}$ and $\Delta^2_-=\{(0,0)\to(1,0)\to(1,1)\}$.
  For every $\mathcal Y_\bullet\in\Cat(\CatInf)$, the Segal condition identifies $\mathcal Y(\Delta^2_\pm)$ with the spines $\mathcal Y_1\times_{d_0,\mathcal Y_0,d_1}\mathcal Y_1$, so $\mathcal Y(\partial(\Delta^1\times\Delta^1))\simeq\mathcal Y_2\times_{\mathcal Y_0\times\mathcal Y_0}\mathcal Y_2$ and restriction to $\Delta^1_{\mathrm{diag}}$ yields
  \[
    \mathcal Y(\Delta^1\times\Delta^1)
    \;\simeq\;
    \mathcal Y_2\mathop{\times}_{d_1,\mathcal Y_1,d_1}\mathcal Y_2
    \;\simeq\;
    \mathcal Y\bigl(\partial(\Delta^1\times\Delta^1)\bigr)
    \mathop{\times}_{(d_1,d_1),\,\mathcal Y_1\times_{\mathcal Y_0\times\mathcal Y_0}\mathcal Y_1,\,\diag_{\mathcal Y_1}}\mathcal Y_1.
  \]
  In the pullback defining $\mathcal F_1^{\mathrm{in}}$, the vertical edges $v\in\{0,1\}$ are fixed by $(\Phi_{0,1},\Phi_{1,1})$ and the horizontal edges $u\in\{0,1\}$ are fixed by $(s_0 d_1,s_0 d_0)$, so pullback pasting gives
  \[
    \mathcal F_1^{\mathrm{in}}
    \;\simeq\;
    \mathbb D_1^{(\mathbf a)}
    \mathop{\times}_{\mathbb D^{(n)}(\partial(\Delta^1\times\Delta^1))\times_{\mathbb M^{(n)}(\partial(\Delta^1\times\Delta^1))}\mathbb M^{(n)}(\Delta^1\times\Delta^1)}
    \mathbb D^{(n)}(\Delta^1\times\Delta^1).
  \]
  Applying the cartesian square above to $\mathbb D_\bullet^{(n)}$ and $\mathbb M_\bullet^{(n)}$ cancels the boundary factors.
  For each $j=(X_0\inertto X_1)\in\mathbb D_1^{(\mathbf a)}$, put
  \[
    c_+(j)=d_1\bigl(\sigma_0(X_0),\Phi_{1,1}(j)\bigr),
    \qquad
    c_-(j)=d_1\bigl(\Phi_{0,1}(j),\sigma_0(X_1)\bigr).
  \]
  Since $\tilde r_0^{(n)}\colon\mathbb D_0^{(n)}\hookrightarrow\mathbb M_0^{(n)}$ is fully faithful and $\tilde r_1^{(n)}$ factors through the full subcategory $\mathcal U_0^{(n)}\hookrightarrow\mathbb M_1^{(n)}$ via $q_1^{(n)}$, the remaining fibre product simplifies to
  \[
    \mathcal F_1^{\mathrm{in}}
    \;\simeq\;
    \mathbb D_1^{(\mathbf a)}
    \mathop{\times}_{(c_+,c_-),\,\mathbb D_1^{(n)}\times_{\mathcal U_0^{(n)}}\mathbb D_1^{(n)},\,\diag}
    \mathbb D_1^{(n)}.
  \]
  Since $q_1^{(n)}$ is a left fibration (Step~3), $\diag\colon\mathbb D_1^{(n)}\to\mathbb D_1^{(n)}\times_{\mathcal U_0^{(n)}}\mathbb D_1^{(n)}$ is a left fibration (\lk{lemma.8.5.4}{Lemma\nobreakspace 8.5.4\null }), and therefore so is its pullback $f_1^{\mathrm{in}}\colon\mathcal F_1^{\mathrm{in}}\to\mathbb D_1^{(\mathbf a)}$.
  For every $j=(X_0\inertto X_1)\in\mathbb D_1^{(\mathbf a)}$, both $c_+(j)$ and $c_-(j)$ lie over $(\phi_1^+(X_1),y_j)\in\mathcal U_0^{(n)}$ with $y_j=\bar\tau_{X_1}\circ\phi_0(j)\circ p_{\phi_0^+(X_0)}$, so
  \[
    (\mathcal F_1^{\mathrm{in}})_j
    \;\simeq\;
    \operatorname{Path}_{\fib_{y_j}(\mu_{\phi_1^+(X_1)})}\bigl(c_+(j),c_-(j)\bigr).
  \]
  For every $j=(X_0\inertto X_1)\in\mathcal H_1$, $X_0$ is an atomic tuple and $\bar\tau_{X_1}\circ\phi_0(j)$ is inert (\lk{section*.84}{Proposition\nobreakspace 1.2.15\null \nobreakspace\textup{{\textup  {(ii)}}\null }}), so \lk{lemma.8.5.1}{Lemma\nobreakspace 8.5.1\null } gives $\fib_{y_j}(\mu_{\phi_1^+(X_1)})\simeq\ast$ and hence $(\mathcal F_1^{\mathrm{in}})_j\simeq\ast$.
  By straightening of left fibrations (\cite[{Proposition~7.4.1.6, \href{https://kerodon.net/tag/05QS}{Tag\nobreakspace 05QS}}]{Lur18}) and initiality of $\iota_1$ (Step~2),
  \[
    \Sect_{\CatInf}(f_1^{\mathrm{in}})
    \;\simeq\;\lim_{j\in\mathcal H_1}(\mathcal F_1^{\mathrm{in}})_j
    \;\simeq\;\ast.
  \]
  Together with $\Sect_{\leq0}\simeq\ast$ (Step~3), this gives $\Sect_{\leq1}\simeq\ast$.

  \item
  \emph{Degrees $b\geq2$.}
  Fix $b\geq2$ and $s_{\leq b-1}\in\Sect_{\leq b-1}$.
  For every $X_\bullet\in\Cat(\CatInf)$, \cite[{Lemma~3.5}]{JT07} gives $X_b\xrightarrow{\simeq}X(\Lambda_1^b)$ since $0<1<b$.
  Applying $X(-)$ to the pushout $\partial\Delta^b=\Lambda_1^b\amalg_{\partial\Delta^{b-1}}d^1(\Delta^{b-1})$ yields a natural equivalence
  \[
    M_b(X_\bullet)
    \;\simeq\;
    X_b\mathop{\times}_{m_{b-1}^X\circ d_1,\,M_{b-1}(X_\bullet),\,m_{b-1}^X}X_{b-1}
  \]
  under which $m_b^X=(\id_{X_b},d_1)$.
  Applying this to $\mathbb D_\bullet^{(\mathbf a)}$ and $\mathcal Q_\bullet^{\mathrm{in}}$ identifies $U_b\simeq\mathcal Q_b^{\mathrm{in}}\times_{d_1^*U_{b-1}}d_1^*\mathcal Q_{b-1}^{\mathrm{in}}$ with $\pi_b=(\id_{\mathcal Q_b^{\mathrm{in}}},(p_b^{\mathrm{in}},d_1^{\mathcal Q^{\mathrm{in}}}))$, fitting into the cartesian square
  \[
    \dg{119}{174.54784pt}{33.81761pt}{33.12013pt}
  \]
  Define $\lambda_b\colon\mathbb D_b^{(\mathbf a)}\xrightarrow{\simeq}\mathbb D^{(\mathbf a)}(\Lambda_1^b)\xrightarrow{s_{\leq b-1}(\Lambda_1^b)}\mathcal Q^{\mathrm{in}}(\Lambda_1^b)\xrightarrow{\simeq}\mathcal Q_b^{\mathrm{in}}$.
  Under the identification of $U_b$, we have $\widetilde\sigma_b=(\lambda_b,(\id_{\mathbb D_b^{(\mathbf a)}},s_{b-1}\circ d_1))$, where both $(p_b^{\mathrm{in}},d_1^{\mathcal Q^{\mathrm{in}}})\circ\lambda_b$ and $(\id_{\mathbb D_b^{(\mathbf a)}},s_{b-1}\circ d_1)$ lie over $d_1^*\widetilde\sigma_{b-1}\colon\mathbb D_b^{(\mathbf a)}\to d_1^*U_{b-1}$.
  Pasting the defining pullback of $\mathcal F_b^{\mathrm{in}}$ with the cartesian square above yields
  \[
    \mathcal F_b^{\mathrm{in}}
    \;\simeq\;
    \mathbb D_b^{(\mathbf a)}
    \mathop{\times}_{(\alpha_b,\beta_b),\,d_1^*\mathcal F_{b-1}^{\mathrm{in}}\times_{\mathbb D_b^{(\mathbf a)}}d_1^*\mathcal F_{b-1}^{\mathrm{in}},\,\diag}
    d_1^*\mathcal F_{b-1}^{\mathrm{in}},
  \]
  where $\alpha_b,\beta_b$ are the two sections of $d_1^*\mathcal F_{b-1}^{\mathrm{in}}\to\mathbb D_b^{(\mathbf a)}$ induced by $d_1^{\mathcal Q^{\mathrm{in}}}\circ\lambda_b$ and $s_{b-1}\circ d_1$.

  We now verify inductively on $b\geq1$ that $f_b^{\mathrm{in}}\colon\mathcal F_b^{\mathrm{in}}\to\mathbb D_b^{(\mathbf a)}$ is a left fibration whose fibre over every $Z\in\mathcal H_b$ is contractible.
  The base case $b=1$ is~\textup{(a)}.
  For $b\geq2$, the induction hypothesis makes $d_1^*\mathcal F_{b-1}^{\mathrm{in}}\to\mathbb D_b^{(\mathbf a)}$ a left fibration, so its diagonal (\lk{lemma.8.5.4}{Lemma\nobreakspace 8.5.4\null }) and the pullback $f_b^{\mathrm{in}}\colon\mathcal F_b^{\mathrm{in}}\to\mathbb D_b^{(\mathbf a)}$ are left fibrations, with fibre
  \[
    (\mathcal F_b^{\mathrm{in}})_Z
    \;\simeq\;
    \operatorname{Path}_{(\mathcal F_{b-1}^{\mathrm{in}})_{d_1 Z}}\bigl(\alpha_b(Z),\beta_b(Z)\bigr)
  \]
  over $Z\in\mathbb D_b^{(\mathbf a)}$.
  For every $Z\in\mathcal H_b$, Step~2 gives $d_1 Z\in\mathcal H_{b-1}$, so $(\mathcal F_{b-1}^{\mathrm{in}})_{d_1 Z}\simeq\ast$ and hence $(\mathcal F_b^{\mathrm{in}})_Z\simeq\ast$.
  By straightening of left fibrations (\cite[{Proposition~7.4.1.6, \href{https://kerodon.net/tag/05QS}{Tag\nobreakspace 05QS}}]{Lur18}) and initiality of $\iota_b$ (Step~2),
  \[
    \Sect_{\CatInf}(f_b^{\mathrm{in}})
    \;\simeq\;\lim_{Z\in\mathcal H_b}(\mathcal F_b^{\mathrm{in}})_Z
    \;\simeq\;\ast.
  \]
  Thus every restriction map $\Sect_{\leq b}\to\Sect_{\leq b-1}$ ($b\geq2$) is an equivalence, and passing to the limit over $b$ gives
  \[
    \Sect_{\Cat_{\mathrm{nu}}(\CatInf)}(p_\bullet^{\mathrm{in}})
    \;\simeq\;\lim_{b\geq0}\Sect_{\leq b}
    \;\simeq\;\ast.
  \]
\end{enumerate}

\emph{Step~5: quasi-unitality of the unique non-unital section.}
Let $s_\bullet^{\mathrm{nu}}\in\Sect_{\Cat_{\mathrm{nu}}(\CatInf)}(p_\bullet^{\mathrm{in}})$ be the contractibly unique non-unital section from Step~4, and let $f_1^{\mathrm{in}}\colon\mathcal F_1^{\mathrm{in}}\to\mathbb D_1^{(\mathbf a)}$ be the degree-$1$ matching-fibre left fibration over $s_0=s_0^{\mathrm{nu}}$.
Pulling back the defining pullback square of $\mathcal F_1^{\mathrm{in}}$ along $s_0^{\mathbb D^{(\mathbf a)}}\colon\mathbb D_0^{(\mathbf a)}\to\mathbb D_1^{(\mathbf a)}$ yields the cartesian square
\[
  \dg{120}{230.38593pt}{31.142pt}{33.9692pt}
\]
Using the section coherence of $s_\bullet^{\mathrm{nu}}$ in $\Cat_{\mathrm{nu}}(\CatInf)$ and $(d_1^{\mathbb D^{(\mathbf a)}},d_0^{\mathbb D^{(\mathbf a)}})\circ s_0^{\mathbb D^{(\mathbf a)}}\simeq\diag_{\mathbb D_0^{(\mathbf a)}}$, the composite $s_1^{\mathrm{nu}}\circ s_0^{\mathbb D^{(\mathbf a)}}$ defines a section of $(s_0^{\mathbb D^{(\mathbf a)}})^*\mathcal F_1^{\mathrm{in}}\to\mathbb D_0^{(\mathbf a)}$ whose $(d_1^{\mathcal Q^{\mathrm{in}}},d_0^{\mathcal Q^{\mathrm{in}}})$-identification is
\[
  (d_1^{\mathcal Q^{\mathrm{in}}},d_0^{\mathcal Q^{\mathrm{in}}})\circ s_1^{\mathrm{nu}}\circ s_0^{\mathbb D^{(\mathbf a)}}
  \;\simeq\;
  (s_0^{\mathrm{nu}}\times s_0^{\mathrm{nu}})\circ(d_1^{\mathbb D^{(\mathbf a)}},d_0^{\mathbb D^{(\mathbf a)}})\circ s_0^{\mathbb D^{(\mathbf a)}}
  \;\simeq\;
  (s_0^{\mathrm{nu}}\times s_0^{\mathrm{nu}})\circ\diag_{\mathbb D_0^{(\mathbf a)}}
  \;\simeq\;
  \diag_{\mathcal Q_0^{\mathrm{in}}}\circ s_0^{\mathrm{nu}}.
\]
Because $p_\bullet^{\mathrm{in}}$ is a morphism in $\Cat(\CatInf)$, $s_0^{\mathcal Q^{\mathrm{in}}}\circ s_0^{\mathrm{nu}}$ also defines a section of $(s_0^{\mathbb D^{(\mathbf a)}})^*\mathcal F_1^{\mathrm{in}}\to\mathbb D_0^{(\mathbf a)}$, with $(d_1^{\mathcal Q^{\mathrm{in}}},d_0^{\mathcal Q^{\mathrm{in}}})$-identification
\[
  (d_1^{\mathcal Q^{\mathrm{in}}},d_0^{\mathcal Q^{\mathrm{in}}})\circ s_0^{\mathcal Q^{\mathrm{in}}}\circ s_0^{\mathrm{nu}}
  \;\simeq\;
  \diag_{\mathcal Q_0^{\mathrm{in}}}\circ s_0^{\mathrm{nu}}.
\]
Since $f_1^{\mathrm{in}}$ is a left fibration, $(s_0^{\mathbb D^{(\mathbf a)}})^*\mathcal F_1^{\mathrm{in}}\to\mathbb D_0^{(\mathbf a)}$ is a left fibration.
Because $\mathbf c$ is an atomic tuple and initial in $\mathbb D_0^{(\mathbf a)}$, we have $s_0^{\mathbb D^{(\mathbf a)}}(\mathbf c)\in\mathcal H_1$, so straightening of left fibrations (\cite[{Proposition~7.4.1.6, \href{https://kerodon.net/tag/05QS}{Tag\nobreakspace 05QS}}]{Lur18}) and Step~4\textup{(a)} give
\[
  \Sect_{\CatInf}\bigl((s_0^{\mathbb D^{(\mathbf a)}})^*\mathcal F_1^{\mathrm{in}}\to\mathbb D_0^{(\mathbf a)}\bigr)
  \;\simeq\;
  (\mathcal F_1^{\mathrm{in}})_{s_0^{\mathbb D^{(\mathbf a)}}(\mathbf c)}
  \;\simeq\;
  \ast.
\]
Hence there exists a path between these two sections whose image in $\Map_{\CatInf}(\mathbb D_0^{(\mathbf a)},\mathcal Q_1^{\mathrm{in}})$ is a homotopy $h\colon s_1^{\mathrm{nu}}\circ s_0^{\mathbb D^{(\mathbf a)}}\simeq s_0^{\mathcal Q^{\mathrm{in}}}\circ s_0^{\mathrm{nu}}$ satisfying the condition of \lk{section*.3095}{Theorem\nobreakspace A.4.1\null \nobreakspace\textup{{\textup  {(ii)}}\null }}.
Thus $s_\bullet^{\mathrm{nu}}$ is quasi-unital.
By \lk{section*.3095}{Theorem\nobreakspace A.4.1\null \nobreakspace\textup{{\textup  {(ii)}}\null }}, $\Sect_{\Cat(\CatInf)}(p_\bullet^{\mathrm{in}})\to\Sect_{\Cat_{\mathrm{nu}}(\CatInf)}(p_\bullet^{\mathrm{in}})\simeq\ast$ is a monomorphism of spaces whose image contains $s_\bullet^{\mathrm{nu}}$, so $\mathcal F_{\bar\tau}\simeq\Sect_{\Cat(\CatInf)}(p_\bullet^{\mathrm{in}})\simeq\ast$.
\end{proof}

As a consequence of \lk{theorem.8.5.5}{Theorem\nobreakspace 8.5.5\null }, automorphisms of $\Mol_k^+$ over realization form a contractible space.

\begin{lemma}[Automorphisms of $\Mol_k^+$ over $\rho_k$ form a contractible space]
\label{lem:actnec-realization-automorphisms}
Let $k\geq0$.
\begin{enumerate}[label=\textup{(\roman*)}]
  \item\ilb{item:actnec-realization-automorphisms-fibre}
  The homotopy fibre
  \[
    \fib_{\rho_k}\Bigl(
      \Aut_{\CatInf}(\Mol_k^+)
      \xrightarrow{\ \rho_{k*}\ }
      \Map_{\widehat{\Cat}_\infty}(\Mol_k^+,\Catn{k})
    \Bigr)
  \]
  is contractible, with basepoint $(\id_{\Mol_k^+},\id_{\rho_k})$.
  \item\ilb{item:actnec-realization-automorphisms-loops}
  Hence the loop fibre
  \[
    \fib_{\id_{\rho_k}}\Bigl(
      \Aut_{\Fun(\Mol_k^+,\Mol_k^+)}(\id_{\Mol_k^+})
      \xrightarrow{\ \rho_{k*}\ }
      \Aut_{\Fun(\Mol_k^+,\Catn{k})}(\rho_k)
    \Bigr)
  \]
  is contractible.
\end{enumerate}
\end{lemma}
\begin{proof}[prf:actnec-realization-automorphisms]
\emph{Assertion~\lk{section*.928}{\textup{{\textup  {(i)}}\null }}.}
Write
\[
  \mathcal A_k=\fib_{\rho_k}\Bigl(
    \Aut_{\CatInf}(\Mol_k^+)
    \xrightarrow{\ \rho_{k*}\ }
    \Map_{\widehat{\Cat}_\infty}(\Mol_k^+,\Catn{k})
  \Bigr),
  \qquad
  x_0=(\id_{\Mol_k^+},\id_{\rho_k})\in\mathcal A_k.
\]
It suffices to show that for every $x=(\alpha,\theta)\in\mathcal A_k$, the path space $\operatorname{Path}_{\mathcal A_k}(x,x_0)$ is contractible.
Let $x=(\alpha,\theta)\in\mathcal A_k$.
The natural equivalence $\theta\colon\rho_k\circ\alpha\xrightarrow{\simeq}\rho_k$ is objectwise inert (\lk{section*.84}{Proposition\nobreakspace 1.2.15\null \nobreakspace\textup{{\textup  {(ii)}}\null }}), and \lk{lemma.8.1.9}{Lemma\nobreakspace 8.1.9\null } implies that $\alpha$ preserves active and inert morphisms.
For every $k$-atom $A\in\Mol_k$, $\theta_A\colon\rho_k(\alpha(A))\xrightarrow{\simeq}\rho_k(A)$ and \lk{lemma.3.4.5}{Lemma\nobreakspace 3.4.5\null } identify $\alpha(A)\simeq A$ in $\Mol_k$, so $\alpha(A)$ lies in the essential image of $\Atom_k\hookrightarrow(\Mol_k^+)^{\Inert}$ (\lk{proposition.7.2.38}{Proposition\nobreakspace 7.2.38\null }).
Moreover, every $\sigma\in\Map_{\Fun(\Mol_k^+,\Mol_k^+)}(\alpha,\id_{\Mol_k^+})$ with $\rho_{k*}(\sigma)\simeq\theta$ is objectwise active and inert by \lk{lemma.8.1.9}{Lemma\nobreakspace 8.1.9\null }, hence a natural equivalence (\lk{proposition.1.2.4}{Proposition\nobreakspace 1.2.4\null }, \lk{theorem.7.1.41}{Theorem\nobreakspace 7.1.41\null }, \lk{convention.7.1.47}{Convention\nobreakspace 7.1.47\null }).
Since $\Aut_{\CatInf}(\Mol_k^+)\hookrightarrow\Map_{\CatInf}(\Mol_k^+,\Mol_k^+)$ and $\Map_{\Fun(\Mol_k^+,\Mol_k^+)}^{\simeq}(\alpha,\id_{\Mol_k^+})\hookrightarrow\Map_{\Fun(\Mol_k^+,\Mol_k^+)}(\alpha,\id_{\Mol_k^+})$ are unions of connected components, \lk{theorem.8.5.5}{Theorem\nobreakspace 8.5.5\null } (at $p=1$, $a_1=n=k$, $\phi_0^+=\alpha$, $\phi_1^+=\id_{\Mol_k^+}$, and $\bar\tau=\theta$) yields
\begin{equations*}[rL]
  \operatorname{Path}_{\mathcal A_k}(x,x_0)
  &\;\simeq\;
  \fib_{\theta}\Bigl(
    \rho_{k*}\colon\Map_{\Fun(\Mol_k^+,\Mol_k^+)}(\alpha,\id_{\Mol_k^+})
    \longrightarrow
    \Map_{\Fun(\Mol_k^+,\Catn{k})}(\rho_k\alpha,\rho_k)
  \Bigr)\\
  &\;\simeq\;\ast.
\end{equations*}

\emph{Assertion~\lk{section*.929}{\textup{{\textup  {(ii)}}\null }}.}
Taking loop spaces of $\mathcal A_k$ at $x_0$ shows that the loop fibre is contractible.
\end{proof}

\begin{construction}[Cell-reversal dualities on $\Mol_n^+$]
\label{con:actnec-duality-plus}
Let $n\geq0$ and let $S\subseteq\{1,\ldots,n\}$.
For $n=0$, set $(-)^{\opd{\varnothing}}=\id_{\Mol_0^+}$.
For $n\geq1$, the involutive autoequivalence $(-)^{\opd{S}}\colon\Catn{n}\xrightarrow{\simeq}\Catn{n}$ of \lk{proposition.4.2.2}{Proposition\nobreakspace 4.2.2\null } preserves $\Free_n$, $\Act$, $\Inert$, $n$-atoms, and all pushouts, hence restricts to an involutive autoequivalence of $\Nest_{n,\bullet}$ (\lk{definition.7.1.27}{Definition\nobreakspace 7.1.27\null }).
Under \lk{corollary.7.1.46}{Corollary\nobreakspace 7.1.46\null } and \lk{theorem.7.1.41}{Theorem\nobreakspace 7.1.41\null }, this defines the \emph{cell-reversal duality} functor
\[
  (-)^{\opd{S}}\colon\Mol_n^+\xrightarrow{\ \simeq\ }\Mol_n^+.
\]
\end{construction}

\begin{lemma}[Cell-reversal dualities preserve the structure of $\Mol_n^+$]
\label{lem:actnec-duality-plus}
Let $n\geq0$ and $S\subseteq\{1,\ldots,n\}$, and let $(-)^{\opd{S}}\colon\Mol_n^+\xrightarrow{\simeq}\Mol_n^+$ be the functor of \lk{construction.8.5.7}{Construction\nobreakspace 8.5.7\null }.
Then:
\begin{enumerate}[label=\textup{(\roman*)}]
  \item\ilb{item:actnec-duality-plus-involution}
  $(-)^{\opd{S}}$ is an involutive autoequivalence of $\Mol_n^+$ extending $(-)^{\opd{S}}$ on $\Mol_n$ and satisfying $\rho_n\circ(-)^{\opd{S}}\simeq(-)^{\opd{S}}\circ\rho_n$.
  \item\ilb{item:actnec-duality-plus-classes}
  $(-)^{\opd{S}}$ preserves active and inert morphisms.
  \item\ilb{item:actnec-duality-plus-presentations}
  Left Kan extension along $(-)^{\opd{S}}$ carries every generalized presentation $W\to \yo B$ to a generalized presentation $W^{\opd{S}}\to \yo(B^{\opd{S}})$.
  \item\ilb{item:actnec-duality-plus-identity}
  For $n=m\geq1$ and $S=\{m\}$, there is a natural equivalence
  \[
    \theta_{\mathrm{dual}}\colon(-)^{\opd{m}}\circ J_{m-1}^m\xrightarrow{\ \simeq\ }J_{m-1}^m
    \qquad\text{in }\Fun\bigl(\Mol_{m-1}^+,\Mol_m^+\bigr),
  \]
  unique up to contractible choice among equivalences realizing $\delta\circ\rho_{m-1}\colon(-)^{\opd{m}}\circ\iota\circ\rho_{m-1}\xrightarrow{\simeq}\iota\circ\rho_{m-1}$ (\lk{definition.4.2.1}{Definition\nobreakspace 4.2.1\null }, \lk{lemma.4.2.3}{Lemma\nobreakspace 4.2.3\null }).
\end{enumerate}
\end{lemma}
\begin{proof}[prf:actnec-duality-plus]
Assertions~\lk{section*.931}{\textup{{\textup  {(i)}}\null }} and~\lk{section*.932}{\textup{{\textup  {(ii)}}\null }} follow from \lk{construction.8.5.7}{Construction\nobreakspace 8.5.7\null }, \lk{proposition.4.2.2}{Proposition\nobreakspace 4.2.2\null }, \lk{corollary.7.1.46}{Corollary\nobreakspace 7.1.46\null }, and \lk{theorem.7.1.41}{Theorem\nobreakspace 7.1.41\null }.
For~\lk{section*.933}{\textup{{\textup  {(iii)}}\null }}, $(-)^{\opd{S}}$ restricts to an autoequivalence of $(\Free_n)^{\Inert}\simeq\Cpd_n$ (\lk{section*.358}{Proposition\nobreakspace 4.2.2\null \nobreakspace\textup{{\textup  {(ii)}}\null }}, \lk{theorem.2.6.2}{Theorem\nobreakspace 2.6.2\null }), so it preserves computad colimits.
Left Kan extension along $(-)^{\opd{S}}$ carries an inert presentation $W\simeq\colim_z\yo E_z$ over $\yo B$ (\lk{lemma.8.3.18}{Lemma\nobreakspace 8.3.18\null }) to the inert presentation $\colim_z\yo(E_z^{\opd{S}})$ over $\yo(B^{\opd{S}})$.
Hence it preserves generalized presentations by \lk{lemma.8.3.19}{Lemma\nobreakspace 8.3.19\null }.

For~\lk{section*.934}{\textup{{\textup  {(iv)}}\null }}, let $m\geq1$.
By \lk{section*.877}{Proposition\nobreakspace 8.2.36\null \nobreakspace\textup{{\textup  {(i)}}\null }}, $J_{m-1}^m\colon\Mol_{m-1}^+\hookrightarrow\Mol_m^+$ is fully faithful with essential image the full subcategory $\cI$ of identity molecules.
These are the molecules with $\Gen_m=\varnothing$ (\lk{proposition.3.2.5}{Proposition\nobreakspace 3.2.5\null }).
Because $(-)^{\opd{m}}$ preserves $\Gen_m=\varnothing$ (\lk{section*.358}{Proposition\nobreakspace 4.2.2\null \nobreakspace\textup{{\textup  {(ii)}}\null }}), it restricts to an autoequivalence of $\cI$, yielding an autoequivalence $\alpha\in\Aut_{\CatInf}(\Mol_{m-1}^+)$ with $(-)^{\opd{m}}\circ J_{m-1}^m\simeq J_{m-1}^m\circ\alpha$.
Applying $\rho_m$ and using $\rho_m\circ J_{m-1}^m\simeq\iota\circ\rho_{m-1}$ (\lk{proposition.8.2.36}{Proposition\nobreakspace 8.2.36\null }) together with $\delta\colon(-)^{\opd{m}}\circ\iota\xrightarrow{\simeq}\iota$ yields
\[
  \iota\circ\rho_{m-1}\circ\alpha
  \;\simeq\;(-)^{\opd{m}}\circ\iota\circ\rho_{m-1}
  \xrightarrow[\ \simeq\ ]{\ \delta\circ\rho_{m-1}\ }\iota\circ\rho_{m-1}.
\]
By full faithfulness of $\iota\colon\Catn{m-1}\hookrightarrow\Catn{m}$, this lifts to a natural equivalence $\theta_\alpha\colon\rho_{m-1}\circ\alpha\xrightarrow{\simeq}\rho_{m-1}$.
By \lk{section*.928}{Lemma\nobreakspace 8.5.6\null \nobreakspace\textup{{\textup  {(i)}}\null }} at $k=m-1$, the pair $(\alpha,\theta_\alpha)$ is equivalent to $(\id_{\Mol_{m-1}^+},\id_{\rho_{m-1}})$ by a path unique up to contractible choice, inducing the asserted equivalence $\theta_{\mathrm{dual}}\colon(-)^{\opd{m}}\circ J_{m-1}^m\xrightarrow{\simeq}J_{m-1}^m$ realizing $\delta\circ\rho_{m-1}$.
\end{proof}

\section{Cancellation and realized endpoint strips}\label{sec:actnec-cylinders-cancellation}

The cancellation operators attach a reversed cell and a cancellation cell to each top generator (\lk{definition.8.6.12}{Definition\nobreakspace 8.6.12\null }).
Realized presentations extend the targets of generalized presentations to free categories (\lk{definition.8.6.13}{Definition\nobreakspace 8.6.13\null }).
For these targets we construct six endpoint strips for every labelled active morphism (\lk{proposition.8.6.21}{Proposition\nobreakspace 8.6.21\null }).
We also describe the cancellation of realized presentations with target in $\Free_m$ for $1\leq m<n$ (\lk{lemma.8.6.22}{Lemma\nobreakspace 8.6.22\null }).

\begin{definition}[Cancellation $2$-computads]
\label{def:actnec-cancel-computads}
The \emph{one-vertex cancellation $2$-computad} $L_0\in\Cpd_2$ is the finite discrete $2$-computad with one vertex $\ast$, two $1$-generators $e,\bar e\colon\ast\to\ast$, and one $2$-generator $\kappa\colon e\circ_0\bar e\Rightarrow 1_\ast$.
For every $[q]\in\Delta$, the \emph{cancellation $2$-computad} $K_q\in\Cpd_2$ is the finite discrete $2$-computad with vertices $\{0,\ldots,q\}$, $1$-generators $e_j\colon j-1\to j$ and $\bar e_j\colon j\to j-1$, and $2$-generators $\kappa_j\colon e_j\circ_0\bar e_j\Rightarrow 1_j$ ($1\leq j\leq q$).
\end{definition}

\begin{lemma}[Cancellation $2$-computads are pasting computads]
\label{lem:actnec-cancel-pasting}
For the cancellation $2$-computads $L_0$ and $K_q$ of \lk{definition.8.6.1}{Definition\nobreakspace 8.6.1\null }:
\begin{enumerate}[label=\textup{(\roman*)}]
  \item\ilb{item:actnec-cancel-pasting-l0}
  $L_0\in\Cpd_2^{\mathrm{paste}}$.
  \item\ilb{item:actnec-cancel-pasting-kq}
  For every $[q]\in\Delta$, $K_q\in\Cpd_2^{\mathrm{paste}}$.
\end{enumerate}
\end{lemma}
\begin{proof}[prf:actnec-cancel-pasting]
The $1$-generators $e,\bar e$ of $L_0$ are loops.
Each has intersecting source and target, contrary to the acyclicity condition in the definition of a torsion-free complex (\cite[{Acyclicity axiom}]{Cam23c}).
We verify pastingness directly.

\emph{Assertion~\lk{section*.936}{\textup{{\textup  {(i)}}\null }}.}
Let $L_0^{\mathrm{str}}\in\Pol_2$ be the strict $2$-polygraph with one vertex $\ast$, $1$-generators $e,\bar e$, and $2$-generator $\kappa\colon e\circ_0\bar e\Rightarrow 1_\ast$.
Put $\mathcal C=\Free_{\Pol_2}(L_0^{\mathrm{str}})\in\Gaunt_2$ (\lk{section*.533}{Lemma\nobreakspace 6.1.3\null \nobreakspace\textup{{\textup  {(iv)}}\null }}), and let $\mathcal M=\Hom_{\mathcal C}(\ast,\ast)$ be its strict monoidal hom $1$-category, writing words on $\{e,\bar e\}$ in functional $\circ_0$-order so that the source of $\kappa$ is $e\bar e$.

\emph{Step~1: Dyck-matching normal form for $\mathcal M$.}
For a word $u=u_1\cdots u_\ell$ of length $\ell=|u|$ on $\{e,\bar e\}$, scan $u$ from left to right, pushing each $e$-position onto a stack and, at each $\bar e$-position, popping the top of the stack if nonempty to form a matched pair $(i,j)$ with $1\leq i<j\leq\ell$, $u_i=e$, and $u_j=\bar e$.
Write $\operatorname{MP}(u)$ for the resulting set of matched pairs.
If $(i_1,j_1),(i_2,j_2)\in\operatorname{MP}(u)$ are distinct with $i_1<i_2<j_1$, then the stack pushes $i_2$ above $i_1$ and must pop $i_2$ before $i_1$ is popped at $j_1$, forcing $j_2<j_1$.
Hence for every two distinct pairs $(i_1,j_1),(i_2,j_2)\in\operatorname{MP}(u)$, the closed intervals $[i_1,j_1]$ and $[i_2,j_2]$ are either disjoint or strictly nested.
Moreover, between $i$ and $j$ for $(i,j)\in\operatorname{MP}(u)$, the stack height remains at least its value just after $i$ and returns to that value just before $j$, so every position $r$ with $i<r<j$ belongs to a matched pair strictly nested inside $(i,j)$.
Finally, deleting an adjacent pair $e\bar e$ at $(i,i+1)$ leaves the stack unchanged on all remaining positions, so the matched pairs of the resulting word correspond bijectively via original positions to $\operatorname{MP}(u)\setminus\{(i,i+1)\}$.

A \emph{Dyck trace} on $u$ is a subset $S\subseteq\operatorname{MP}(u)$ closed downward under strict nesting: if $(i',j')\in\operatorname{MP}(u)$ satisfies $i<i'<j'<j$ for some $(i,j)\in S$, then $(i',j')\in S$.
Endow $S$ with the partial order $(i',j')\leq(i,j)\iff i\leq i'<j'\leq j$, which is antisymmetric because strict containment increases $j-i$.
Its target word deletes the endpoints $\{i,j\}$ of all $(i,j)\in S$ from $u$.

Present a strict monoidal category $\mathcal M'$ with objects the words on $\{e,\bar e\}$ and morphisms the paths of elementary rewrites replacing an adjacent subword $e\bar e$ by the empty word via $\kappa$, modulo swaps of consecutive rewrites on disjoint subwords.
Composition concatenates paths, tensor concatenates words and applies the two paths in their subwords, and disjoint swaps enforce functoriality of tensor.
The universal property of $\mathcal M'$ makes the one-object strict $2$-category $B\mathcal M'$ satisfy the defining pushout in $\StrCat_2$ for $\mathcal C=\Free_{\Pol_2}(L_0^{\mathrm{str}})$ (\lk{definition.6.1.2}{Definition\nobreakspace 6.1.2\null }), so $B\mathcal M'\cong\mathcal C$ and $\mathcal M'\cong\mathcal M$.
Tracking original positions of $u$ through a rewrite path identifies the matching after each step with $\operatorname{MP}(u)$ minus the pairs already deleted.
A pair can therefore be deleted only after all pairs strictly nested inside it.
This determines a Dyck trace $S\subseteq\operatorname{MP}(u)$ and a linear extension of $S$.
Conversely, given a Dyck trace $S$ and a linear extension of $S$, executing the cancellations in that order ensures that for each $(i,j)\in S$, all positions strictly between $i$ and $j$ have already been deleted when $(i,j)$ is reached, so $i$ and $j$ are adjacent.
Incomparable pairs of $S$ have disjoint closed intervals.
Moreover, every two linear extensions of a finite poset differ by a finite sequence of swaps of adjacent incomparable elements, obtained by moving the first element of the target order to the front one incomparable step at a time.
These swaps correspond to disjoint swaps in $\mathcal M'$ and preserve both $S$ and the position-tracking bijection on surviving letters.
Hence outgoing arrows from $u$ in $\mathcal M$ are in bijection with Dyck traces $S$ on $u$.

Consequently, for every $d\geq0$, $\mathrm N(\mathcal M)_d$ is in bijection with tuples $(u;S_1\mid\cdots\mid S_d)$ consisting of a source word $u$, a Dyck trace $S\subseteq\operatorname{MP}(u)$, and an ordered partition $(S_1\mid\cdots\mid S_d)$ of $S$ into $d$ possibly empty blocks whose prefix unions are order ideals of $S$; at $d=0$, $S=\varnothing$ with the empty $0$-block partition.
Inner faces merge consecutive blocks, $d_0$ deletes the endpoints of $S_1$ from $u$ and keeps $(S_2\mid\cdots\mid S_d)$ on surviving positions, $d_d$ drops $S_d$, and degeneracies insert empty blocks.

\emph{Step~2: inner-horn filtration of the antichain subcomplex $Q\hookrightarrow\mathrm N(\mathcal M)$.}
Let $Q\subseteq\mathrm N(\mathcal M)$ consist of the simplices $(u;S_1\mid\cdots\mid S_d)$ whose poset $S$ is an antichain.
Since degeneracies preserve $S$ and faces restrict $S$ to a subposet, $Q$ is a simplicial subset of $\mathrm N(\mathcal M)$ with $Q_0=\mathrm N(\mathcal M)_0$.
In an antichain $S$, downward closure ensures that no element of $S$ contains a strictly nested matched pair, so every pair in $S$ is an adjacent $e\bar e$ in $u$.
Collapsing each adjacent pair $(i,i+1)\in S_c$ ($1\leq c\leq d$) to $(\kappa,c)$ identifies $Q_d$ bijectively with the free monoid $\operatorname{FreeMon}(\{e,\bar e\}\sqcup(\{\kappa\}\times\{1,\ldots,d\}))$.

For every nondegenerate $d$-simplex $\sigma=(u;S_1\mid\cdots\mid S_d)\in\mathrm N(\mathcal M)\setminus Q$, all $d$ blocks are nonempty and the set $M\subsetneq S$ of minimal elements of $S$ is a proper nonempty order ideal.
Let $k\in\{1,\ldots,d\}$ be the smallest index with $S_k\not\subseteq M$.
If $S_k\cap M\neq\varnothing$, then $S_1\cup\cdots\cup S_{k-1}\cup(S_k\cap M)\subseteq M$ is an order ideal of $S$, so splitting $S_k$ into $U=S_k\cap M$ followed by $V=S_k\setminus M$ produces a pair $(\sigma,\sigma^+)$ of nondegenerate simplices with $\sigma=d_k\sigma^+$ and $\dim(\sigma^+)=d+1$.
Since $|S_k|=|U|+|V|\geq2$ and all other blocks are nonempty, we have $1\leq k\leq d<|S|$.
If $S_k\cap M=\varnothing$, then $k\geq2$ because the nonempty finite order ideal $S_1$ meets $M$; merging $S_{k-1}\subseteq M$ with $S_k$ gives $\sigma^-=d_{k-1}\sigma$ whose split recovers $(\sigma^-,\sigma)$.
These mutually inverse operations partition the nondegenerate simplices of $\mathrm N(\mathcal M)\setminus Q$ into pairs $(\sigma,\sigma^+)$ with $\sigma=d_k\sigma^+$ and $0<k<d+1$.

Rank each pair $(\sigma,\sigma^+)$ lexicographically by $(|u|,|S|,d,-k)$.
Since there are $2^{|u'|}$ words of length $|u'|\leq|u|$, each satisfying $|S'|\leq\lfloor|u'|/2\rfloor$ and $1\leq k'\leq d'<|S'|$, only finitely many pairs have rank at most $(|u|,|S|,d,-k)$.
Choosing a linear order within each rank level enumerates all pairs in order type~$\omega$.
Let $(\sigma,\sigma^+)$ be a pair of rank $(|u|,|S|,d,-k)$, fix $p\in\{0,\ldots,d+1\}\setminus\{k\}$, and put $\tau=d_p\sigma^+$.
Since all $d+1$ blocks of $\sigma^+$ are nonempty, $\tau$ is nondegenerate.
If $\tau\notin Q$, then one of the following four cases holds:
\begin{enumerate}[label=\textup{(\alph*)}]
  \item
  if $p=0$, deleting the nonempty first block of $\sigma^+$ deletes at least two letters from $u$, which strictly decreases $|u|$;
  \item
  if $p=d+1$, the source word $u$ is unchanged and dropping the nonempty last block strictly decreases $|S|$;
  \item
  if $1\leq p<k$ or $k+2\leq p\leq d$, merging two blocks either inside $M$ or after $V$ preserves $(|u|,|S|)$ and leaves $V$ as the first block not contained in $M$ with $V\cap M=\varnothing$, so $\tau$ is the upper simplex of a pair whose lower simplex has dimension $d-1<d$;
  \item
  if $p=k+1$ ($k<d$), merging $V$ with $S_{k+1}$ preserves $(|u|,|S|)$; if $S_{k+1}\cap M=\varnothing$, then $\tau$ is the upper simplex of a pair of lower dimension $d-1<d$, whereas if $S_{k+1}\cap M\neq\varnothing$, then $\tau$ is the lower simplex of a pair of lower dimension $d$ and split index $k+1>k$.
\end{enumerate}
Thus every facet $d_p\sigma^+$ ($p\neq k$) lies in $Q$ or in a pair of strictly smaller rank.
Moreover, $\sigma$ and $\sigma^+$ are absent before their step in the $\omega$-enumeration because each earlier pushout along $\Lambda_{k'}^{d'+1}\hookrightarrow\Delta^{d'+1}$ adds only its own nondegenerate pair and their degeneracies.
Hence $Q\hookrightarrow\mathrm N(\mathcal M)$ is an $\omega$-indexed sequential composite of pushouts of single inner horn inclusions $\Lambda_k^{d+1}\hookrightarrow\Delta^{d+1}$ ($0<k<d+1$), and is therefore inner anodyne.

\emph{Step~3: lower-row identification and pastingness.}
Apply \lk{lemma.6.2.8}{Lemma\nobreakspace 6.2.8\null } at $d=2$ to $L_0\in\Cpd_2$, with expanded $1$-computads $L_0^{(m)}$, realizations $T_m=\Free L_0^{(m)}$, and simplicial space $V_\bullet$ (\lk{construction.6.2.5}{Construction\nobreakspace 6.2.5\null }).
For every $m\geq0$, $L_0^{(m)}$ is the discrete $1$-computad with one vertex $\ast$ and loops $\{e,\bar e\}\sqcup(\{\kappa\}\times\{1,\ldots,m\})$, so $T_m\simeq\Free_{\Pol_1}((L_0^{(m)})^{\mathrm{str}})$ is the gaunt delooping of $\operatorname{FreeMon}(\{e,\bar e\}\sqcup(\{\kappa\}\times\{1,\ldots,m\}))$ (\lk{corollary.6.1.14}{Corollary\nobreakspace 6.1.14\null }, \lk{section*.549}{Theorem\nobreakspace 6.1.12\null \nobreakspace\textup{{\textup  {(ii)}}\null }}).
By \lk{section*.574}{Lemma\nobreakspace 6.2.8\null \nobreakspace\textup{{\textup  {(i)}}\null }}, the space
\[
  V_m\;\simeq\;\Map(c_1,T_m)\;\simeq\;\operatorname{FreeMon}\bigl(\{e,\bar e\}\sqcup(\{\kappa\}\times\{1,\ldots,m\})\bigr)
\]
is discrete for every $m\geq0$, so $V_\bullet$ is a simplicial set.
Each operator $\theta\colon[m']\to[m]$ acts as the monoid homomorphism fixing $e,\bar e$ and sending $(\kappa,i)$ to $1_\ast$ if $\theta(0)\geq i$, to $e\bar e$ if $\theta(m')\leq i-1$, and to $(\kappa,j)$ if $\theta(j-1)<i\leq\theta(j)$ (\lk{construction.6.2.5}{Construction\nobreakspace 6.2.5\null }).
In the simplicial monoid $Q_\bullet\subseteq\mathrm N(\mathcal M)$, each $(\kappa,i)$ represents the $m$-chain jumping from $e\bar e$ to $1_\ast$ via $\kappa$ at step~$i$, whose pullback along $\theta\colon[m']\to[m]$ obeys the identical three-branch rule, while $e$ and $\bar e$ represent constant chains.
Hence the levelwise word bijections of Step~2 assemble into an isomorphism of simplicial sets $V_\bullet\xrightarrow{\cong}Q_\bullet$, and therefore an equivalence $V_\bullet\simeq Q_\bullet$ in $\Fun(\Delta^{\op},\Spa)$.

By Step~2 and \cite[{Corollary~4.5.4.14, \href{https://kerodon.net/tag/01EJ}{Tag\nobreakspace 01EJ}}]{Lur18}, $Q\hookrightarrow\mathrm N(\mathcal M)$ is a categorical equivalence of simplicial sets bijective on vertices ($Q_0=\mathrm N(\mathcal M)_0$).
Since $\mathrm N(\mathcal M)$ is Segal, \lk{lemma.2.2.5}{Lemma\nobreakspace 2.2.5\null } and \lk{section*.576}{Lemma\nobreakspace 6.2.8\null \nobreakspace\textup{{\textup  {(iii)}}\null }} give the equivalences
\[
  \Lseg_\Delta(V_\bullet)
  \;\simeq\;\Lseg_\Delta(Q)
  \;\xrightarrow{\ \simeq\ }\;\Lseg_\Delta\bigl(\mathrm N(\mathcal M)\bigr)
  \;\simeq\;\mathrm N(\mathcal M).
\]
Evaluating at degree~$1$ yields $\Map(c_2,\Free L_0)\simeq\mathrm N(\mathcal M)_1$, which is discrete.
Since $(L_0)_{\leq1}$ is a discrete $1$-computad and hence pasting (\lk{corollary.6.1.14}{Corollary\nobreakspace 6.1.14\null }), \lk{corollary.6.1.5}{Corollary\nobreakspace 6.1.5\null } yields $L_0\in\Cpd_2^{\mathrm{paste}}$.

\emph{Assertion~\lk{section*.937}{\textup{{\textup  {(ii)}}\null }}.}
Fix $[q]\in\Delta$.
Sending every vertex $r\in\{0,\ldots,q\}$ to $\ast$, every $e_j$ to $e$, every $\bar e_j$ to $\bar e$, and every $\kappa_j$ to $\kappa$ respects all $0$- and $1$-boundaries ($e_j\circ_0\bar e_j\mapsto e\circ_0\bar e$ and $1_j\mapsto 1_\ast$) and therefore defines a computad map $K_q\to L_0$ in $\Cpd_2$.
Since $K_q$ is discrete and $L_0\in\Cpd_2^{\mathrm{paste}}$ by~\lk{section*.936}{\textup{{\textup  {(i)}}\null }}, \lk{proposition.6.1.17}{Proposition\nobreakspace 6.1.17\null } yields $K_q\in\Cpd_2^{\mathrm{paste}}$.
\end{proof}

\begin{lemma}[Equivalences of cell-attachment-preserving functors are detected on globes]
\label{lem:actnec-globe-detection}
Let $m\geq0$, let $\cD$ be an $\infty$-category admitting small space-indexed coproducts and pushouts, and let $F,G\colon\Free_m\to\cD$ be functors preserving small space-indexed coproducts $E\times A$ ($E\in\Spa$, $A\in\Free_m$) and every skeletal cell-attachment pushout
\[
  X_{\leq d}\;\simeq\;X_{\leq d-1}\mathop{\amalg}_{E\times\partial c_d}(E\times c_d)
  \qquad\bigl(1\leq d\leq m,\;X\in\Free_m,\;E=\Gen_d(X)\bigr)
\]
of \lk{definition.2.1.2}{Definition\nobreakspace 2.1.2\null } (viewed in $\Free_m$ via \lk{lemma.1.1.29}{Lemma\nobreakspace 1.1.29\null }).
Let $\beta\colon F\Rightarrow G$ be a natural transformation.
\begin{enumerate}[label=\textup{(\roman*)}]
  \item\ilb{item:actnec-globe-detection-equiv}
  If $\beta_{c_r}$ is an equivalence for every $0\leq r\leq m$, then $\beta_X$ is an equivalence for every $X\in\Free_m$.
\end{enumerate}
\end{lemma}
\begin{proof}[prf:actnec-globe-detection]
First observe by induction on $d\geq1$ that $\partial c_d\in\Free_{d-1}$ (\lk{notation.1.1.26}{Notation\nobreakspace 1.1.26\null }, \lk{definition.2.1.2}{Definition\nobreakspace 2.1.2\null }): $\partial c_1=\{-,+\}\times c_0\in\Free_0$, and for $d\geq2$ we have $\partial c_d=c_{d-1}\amalg_{\partial c_{d-1}}c_{d-1}\simeq\partial c_{d-1}\amalg_{\{-,+\}\times\partial c_{d-1}}(\{-,+\}\times c_{d-1})$, a free $(d-1)$-cell attachment on $\partial c_{d-1}\in\Free_{d-2}$.

We prove by induction on $0\leq d\leq m$ that $\beta_X$ is an equivalence for every $X\in\Free_d\subseteq\Free_m$ (that is, $X\simeq\iota_{d,m}(\Free K)$ with $K\in\Cpd_d$).
For $d=0$, $X\simeq E\times c_0$ with $E=\Gen_0(X)\in\Spa$; since $F$ and $G$ preserve small space-indexed coproducts, $\beta_X\simeq\coprod_E\beta_{c_0}$ is an equivalence because $\beta_{c_0}$ is an equivalence.
For $1\leq d\leq m$, \lk{definition.2.1.2}{Definition\nobreakspace 2.1.2\null } and \lk{section*.70}{Lemma\nobreakspace 1.1.29\null \nobreakspace\textup{{\textup  {(i)}}\null }} express $X$ as the skeletal cell-attachment pushout $X\simeq X_{\leq d-1}\amalg_{E\times\partial c_d}(E\times c_d)$ in $\Free_m$, with $X_{\leq d-1},\partial c_d\in\Free_{d-1}$.
Since $F$ and $G$ preserve this pushout and small space-indexed coproducts, $\beta_X$ is the map on pushouts induced by $\beta_{X_{\leq d-1}}$ (an equivalence by the induction hypothesis), $\coprod_E\beta_{\partial c_d}$ (an equivalence by the induction hypothesis since $\partial c_d\in\Free_{d-1}$), and $\coprod_E\beta_{c_d}$ (an equivalence by assumption on $c_d$).
As equivalences in $\cD$ are closed under pushouts, $\beta_X$ is an equivalence.
Taking $d=m$ concludes the proof.
\end{proof}

\begin{lemma}[The $\Theta_m$-nerve preserves cell-attachment pushouts]
\label{lem:actnec-theta-nerve-cell-attachments}
Let $m\geq0$.
\begin{enumerate}[label=\textup{(\roman*)}]
  \item\ilb{item:actnec-theta-nerve-cell-attachments-pushout}
    For every $1\leq d\leq m$, every $B\in\Catn{d}$, every $E\in\Spa$, and every $\pi\colon E\to\Map(\partial c_d,B)$, the restricted $\Theta_m$-nerve $N_{\Theta_m}\colon\Catn{m}\hookrightarrow\Seg(\Theta_m)$ (\lk{notation.5.3.5}{Notation\nobreakspace 5.3.5\null }, \lk{proposition.A.3.17}{Proposition\nobreakspace A.3.17\null }) carries the pushout square
    \[
      \iota_{d,m}\bigl(B[\pi]\bigr)
      \;\simeq\;
      \iota_{d,m}(B)\mathop{\amalg}_{E\times\partial c_d}(E\times c_d)
    \]
    (\lk{definition.2.1.1}{Definition\nobreakspace 2.1.1\null }, \lk{lemma.1.1.29}{Lemma\nobreakspace 1.1.29\null }) to a pushout square in $\Seg(\Theta_m)$.
    Moreover, $N_{\Theta_m}|_{\Free_m}\colon\Free_m\to\Seg(\Theta_m)$ preserves small space-indexed coproducts $E\times A$ ($E\in\Spa$, $A\in\Free_m$).
  \item\ilb{item:actnec-theta-nerve-cell-attachments-consumers}
    Suppose $m\geq1$.
    Let $F$ be either dimension inclusion $\iota\colon\Catn{m}\to\Catn{m+1}$ or $\iota\circ(-)^{\opd{m}}$.
    The functors $N_{\Theta_{m+1}}\circ F$ on $\Free_m$ and $N_{\Theta_m}\circ\iota$ on $\Free_{m-1}$ preserve the coproducts and pushouts of \lk{lemma.8.6.3}{Lemma\nobreakspace 8.6.3\null }.
    For every $r\geq0$ and every left adjoint $L$ defined on $\Seg(\Theta_r)$, the functor $L\circ N_{\Theta_r}$ on $\Free_r$ preserves the coproducts and pushouts of \lk{lemma.8.6.3}{Lemma\nobreakspace 8.6.3\null } in dimension $r$.
\end{enumerate}
\end{lemma}
\begin{proof}[prf:actnec-theta-nerve-cell-attachments]
\emph{Assertion~\lk{section*.941}{\textup{{\textup  {(i)}}\null }}.}
For $E\in\Spa$ and $A=\Free K\in\Free_m$ ($K\in\Cpd_m$), we have $E\times A\simeq\Free(E\times K)$ (\lk{proposition.2.7.2}{Proposition\nobreakspace 2.7.2\null }, \lk{lemma.2.1.7}{Lemma\nobreakspace 2.1.7\null }), so \lk{section*.523}{Theorem\nobreakspace 5.3.28\null \nobreakspace\textup{{\textup  {(iv)}}\null }} gives $N_{\Theta_m}(E\times A)\simeq\coprod_E^{\Seg(\Theta_m)}N_{\Theta_m}(A)$.

Now fix $1\leq d\leq m$ and $B[\pi]$ in $\Catn{d}$.
By \lk{proposition.5.3.7}{Proposition\nobreakspace 5.3.7\null }, $\delta_m^*\colon\Seg(\Theta_m)\xrightarrow{\simeq}\Seg^{\mathrm{red}}(\Delta^{\times m})$ satisfies $\delta_m^*\circ N_{\Theta_m}\simeq N_m$ (\lk{proposition.A.3.17}{Proposition\nobreakspace A.3.17\null }), so it suffices to check the pushout under $N_m$ in $\Seg^{\mathrm{red}}(\Delta^{\times m})$.
First consider $m=d$.
In $\PSh(\Delta^{\times d})$, every directional Segalification $\Lseg_j$ ($1\leq j\leq d$, \lk{notation.2.2.1}{Notation\nobreakspace 2.2.1\null }) is the localization at the coordinate-$j$ spine inclusions, which belong to the localizing class $S_{\Delta^{\times d}}$ of $\Lseg_{\Delta^{\times d}}\colon\PSh(\Delta^{\times d})\to\Seg^{\mathrm{red}}(\Delta^{\times d})$ (\lk{definition.5.3.3}{Definition\nobreakspace 5.3.3\null }).
Hence the composite
\[
  N_d^{\mathrm{pw}}(B,\pi)
  =N_d(B)\mathop{\amalg}_{E\times N_d(\partial c_d)}^{\PSh}\bigl(E\times N_d(c_d)\bigr)
  \longrightarrow\Lseg_d\cdots\Lseg_1 N_d^{\mathrm{pw}}(B,\pi)
  \xrightarrow{\ \simeq\ }N_d\bigl(B[\pi]\bigr)
\]
of \lk{notation.2.3.3}{Notation\nobreakspace 2.3.3\null } and \lk{theorem.2.3.22}{Theorem\nobreakspace 2.3.22\null } is an $S_{\Delta^{\times d}}$-equivalence whose target lies in $\Seg^{\mathrm{red}}(\Delta^{\times d})$ (\lk{theorem.A.3.6}{Theorem\nobreakspace A.3.6\null }).
Applying the colimit-preserving reflector $\Lseg_{\Delta^{\times d}}$ \cite[{Corollary~7.1.4.28, \href{https://kerodon.net/tag/02KE}{Tag\nobreakspace 02KE}}]{Lur18} therefore exhibits $N_d(B[\pi])$ as the pushout
\[
  N_d\bigl(B[\pi]\bigr)
  \;\simeq\;
  N_d(B)\mathop{\amalg}_{E\times^{\Seg^{\mathrm{red}}}N_d(\partial c_d)}^{\Seg^{\mathrm{red}}(\Delta^{\times d})}
  \bigl(E\times^{\Seg^{\mathrm{red}}}N_d(c_d)\bigr)
\]
in $\Seg^{\mathrm{red}}(\Delta^{\times d})$.
For general $m\geq d$, let $\pr\colon(\Delta^{\op})^m\to(\Delta^{\op})^d$ drop the last $m-d$ coordinates and let $z\colon(\Delta^{\op})^d\to(\Delta^{\op})^m$ insert $[0]^{m-d}$.
As in \lk{section*.54}{Proposition\nobreakspace 1.1.24\null \nobreakspace\textup{{\textup  {(i)}}\null }}, because $[0]$ is initial in $\Delta^{\op}$ we have $z\dashv\pr$ and hence $\pr^*\dashv z^*$ on presheaves; both $\pr^*$ and $z^*$ preserve reducedness and the Segal conditions, so $\pr^*\colon\Seg^{\mathrm{red}}(\Delta^{\times d})\to\Seg^{\mathrm{red}}(\Delta^{\times m})$ is a left adjoint and therefore preserves all small colimits \cite[{Corollary~7.1.4.28, \href{https://kerodon.net/tag/02KE}{Tag\nobreakspace 02KE}}]{Lur18}.
Since $N_m\circ\iota_{d,m}\simeq\pr^*\circ N_d$ (\lk{section*.54}{Proposition\nobreakspace 1.1.24\null \nobreakspace\textup{{\textup  {(i)}}\null }}), applying $\pr^*$ carries the pushout square in $\Seg^{\mathrm{red}}(\Delta^{\times d})$ to the required pushout square in $\Seg^{\mathrm{red}}(\Delta^{\times m})$.
The span terms agree with the nerves of the corresponding space-indexed coproducts (\lk{lemma.2.3.1}{Lemma\nobreakspace 2.3.1\null }).

\emph{Assertion~\lk{section*.942}{\textup{{\textup  {(ii)}}\null }}.}
The assertion for $L\circ N_{\Theta_r}$ follows from~\lk{section*.941}{\textup{{\textup  {(i)}}\null }}, since $L$ is a left adjoint \cite[{Corollary~7.1.4.28, \href{https://kerodon.net/tag/02KE}{Tag\nobreakspace 02KE}}]{Lur18}.
For $N_{\Theta_{m+1}}\circ F$, note that $\iota\colon\Catn{m}\hookrightarrow\Catn{m+1}$ preserves all small colimits and globular structure (\lk{lemma.1.1.29}{Lemma\nobreakspace 1.1.29\null }), while $(-)^{\opd{m}}$ is an autoequivalence of $\Catn{m}$ sending each $d$-cell attachment $B[\pi]$ to $B^{\opd{m}}[\pi^{\opd{m}}]$ with $(\partial c_d)^{\opd{m}}\simeq\partial c_d$ and $(c_d)^{\opd{m}}\simeq c_d$ compatibly (\lk{section*.357}{Proposition\nobreakspace 4.2.2\null \nobreakspace\textup{{\textup  {(i)}}\null }}, \lk{section*.358}{Proposition\nobreakspace 4.2.2\null \nobreakspace\textup{{\textup  {(ii)}}\null }}).
Hence $F$ carries every skeletal cell-attachment pushout in $\Free_m$ to a cell-attachment pushout in $\Catn{m+1}$ (and preserves space-indexed coproducts), so $N_{\Theta_{m+1}}\circ F$ (and likewise $N_{\Theta_m}\circ\iota$) satisfies the hypotheses of \lk{lemma.8.6.3}{Lemma\nobreakspace 8.6.3\null } by~\lk{section*.941}{\textup{{\textup  {(i)}}\null }}.
\end{proof}

\begin{lemma}[Spines of suspensions as fibre products]
\label{lem:nerve-spine-of-suspensions}
Let $m\geq0$, $k\geq1$, and $D_1,\ldots,D_k\in\Catn{m}$.
For each $1\leq r\leq k$, let $\pi_r\colon[k]\to c_1$ be the morphism in $\Theta_1=\Delta$ sending $0,\ldots,r-1\mapsto0$ and $r,\ldots,k\mapsto1$.
Set
\[
  L(D_1,\ldots,D_k)=\Sigma D_1\mathop{\amalg}_{c_0}\cdots\mathop{\amalg}_{c_0}\Sigma D_k,
  \qquad
  P(D_1,\ldots,D_k)=[k]\mathop{\times}_{(c_1)^k}\prod_{r=1}^k\Sigma D_r
\]
in $\Catn{m+1}$, where the pullback is formed along $(\pi_1,\ldots,\pi_k)\colon[k]\to(c_1)^k$ and the suspensions $\Sigma D_r\to\Sigma\{\bullet\}=c_1$ of the terminal maps $D_r\to\{\bullet\}$.
Then:
\begin{enumerate}[label=\textup{(\roman*)}]
  \item\ilb{item:nerve-spine-of-suspensions-pullback}
  Pulling back the spine cocone $[1]\amalg_{c_0}\cdots\amalg_{c_0}[1]\xrightarrow{\simeq}[k]$ along $P(D_1,\ldots,D_k)\to[k]$ induces a natural equivalence
  \[
    \phi_k(D_1,\ldots,D_k)\colon L(D_1,\ldots,D_k)\xrightarrow{\ \simeq\ }P(D_1,\ldots,D_k)
    \qquad\text{in }\Catn{m+1}.
  \]
  \item\ilb{item:nerve-spine-of-suspensions-homs-gaunt}
  For all $0\leq a,b\leq k$, we have $\Hom_{L(D_1,\ldots,D_k)}(a,b)=\varnothing$ when $a>b$, and
  \[
    \Hom_{L(D_1,\ldots,D_k)}(a,b)\;\simeq\;\prod_{r=a+1}^b D_r
    \qquad(0\leq a\leq b\leq k),
  \]
  where the empty product at $a=b$ is $\{\bullet\}$.
  Moreover, if $D_1,\ldots,D_k\in\Gaunt_m$, then $L(D_1,\ldots,D_k)$ lies in $\Gaunt_{m+1}$ and agrees with the strict $\circ_0$-spine pushout in $\Gaunt_{m+1}$ of the gaunt suspensions $\Sigma D_r$.
  \item\ilb{item:nerve-spine-of-suspensions-separation}
  The composite
  \[
    (\pr_r\circ\phi_k)_{1\leq r\leq k}\colon L(D_1,\ldots,D_k)\longrightarrow\prod_{r=1}^k\Sigma D_r
  \]
  is a monomorphism in $\Catn{m+1}$.
  For all $1\leq r,s\leq k$, the restriction of $\pr_s\circ\phi_k$ to the summand $\Sigma D_r$ is $\id_{\Sigma D_s}$ when $r=s$, the constant functor at $+$ when $s<r$, and the constant functor at $-$ when $s>r$.
  In particular, for every $Z\in\Catn{m+1}$, two functors $Z\to L(D_1,\ldots,D_k)$ in $\Catn{m+1}$ agree whenever, for every $1\leq s\leq k$, their composites with $\pr_s\circ\phi_k$ agree.
\end{enumerate}
\end{lemma}
\begin{proof}[prf:nerve-spine-of-suspensions]
\emph{Step~0: $\Sigma D\times_{c_1}\{\epsilon\}\simeq c_0$.}
Let $D\in\Catn{m}$ and $\epsilon\in\{-,+\}$, identifying $\{-\},\{+\}$ with $\{0\},\{1\}\hookrightarrow c_1$.
Under \lk{section*.336}{Lemma\nobreakspace 4.1.2\null \nobreakspace\textup{{\textup  {(i)}}\null }} (\lk{equation.4.1}{Equation\nobreakspace 4.1\null }), the nerve map $N_{m+1}(\Sigma D)=\mathbf{S}D\to N_{m+1}(c_1)=p_1^*\Delta^1$ sends the $\{\epsilon\}$-summand to $\const_\epsilon$ and every surjection summand to its surjection in $\Delta^1$.
Hence its fibre over $\const_\epsilon=N_{m+1}(\{\epsilon\})$ is $\{\epsilon\}\simeq\ast=N_{m+1}(c_0)$ in every multisimplicial degree.
Since $N_{m+1}$ is fully faithful and preserves limits (\lk{theorem.A.3.6}{Theorem\nobreakspace A.3.6\null }), we obtain natural equivalences $\Sigma D\times_{c_1}\{\epsilon\}\simeq c_0$.

\emph{Assertion~\lk{section*.944}{\textup{{\textup  {(i)}}\null }}.}

\emph{Step~1: construction of $\phi_k$.}
Extend the notation to $k=0$ by setting $L()=c_0=P()$ and $\phi_0=\id_{c_0}$.
Assume $k\geq1$.
For each $1\leq s\leq k$, let $e_s\colon[1]\hookrightarrow[k]$ send $0\mapsto s-1$ and $1\mapsto s$; for each $0\leq j\leq k$, let $v_j\colon c_0\hookrightarrow[k]$ pick the object~$j$.
Together these form the spine inclusions of $[1]\amalg_{c_0}\cdots\amalg_{c_0}[1]\xrightarrow{\simeq}[k]$ (\lk{section*.51}{Proposition\nobreakspace 1.1.21\null \nobreakspace\textup{{\textup  {(ii)}}\null }}, \lk{section*.70}{Lemma\nobreakspace 1.1.29\null \nobreakspace\textup{{\textup  {(i)}}\null }}).
For all $1\leq r,s\leq k$, the composite $\pi_r\circ e_s$ factors through $\{+\}$ when $r<s$, equals $\id_{c_1}$ when $r=s$, and factors through $\{-\}$ when $r>s$.
For every $1\leq s\leq k$ and every $0\leq j\leq k$, Step~0 therefore gives $P(D_1,\ldots,D_k)\times_{[k],e_s}[1]\simeq\Sigma D_s$ and $P(D_1,\ldots,D_k)\times_{[k],v_j}c_0\simeq c_0$.
Pulling back the spine cocone along $P(D_1,\ldots,D_k)\to[k]$ thus induces a natural morphism $\phi_k(D_1,\ldots,D_k)\colon L(D_1,\ldots,D_k)\to P(D_1,\ldots,D_k)$ in $\Catn{m+1}$.

\emph{Step~2: reduction to $D_r=c_{a_r}$.}
We prove by induction on $k\geq0$ that $\phi_k(D_1,\ldots,D_k)$ is an equivalence for all $D_1,\ldots,D_k\in\Catn{m}$.
The case $k=0$ is $\phi_0=\id_{c_0}$.
For $k=1$, we have $\pi_1=\id_{c_1}$, so $P(D_1)=c_1\times_{c_1}\Sigma D_1\simeq\Sigma D_1=L(D_1)$ via $\phi_1$.
Assume $k\geq2$ and the claim for all spine lengths smaller than $k$.
Fix $1\leq r\leq k$ and objects $D_s\in\Catn{m}$ for $s\neq r$.
Put $L_-=L(D_1,\ldots,D_{r-1})$, $L_+=L(D_{r+1},\ldots,D_k)$, and $Q_r=[k]\times_{(c_1)^{k-1}}\prod_{s\neq r}\Sigma D_s$, equipped with $\eta_r\colon Q_r\to[k]\xrightarrow{\pi_r}c_1$, so that $P(D_1,\ldots,D_k)\simeq\eta_r^*(\Sigma D_r)$.
In $\Gaunt_{m+1}\hookrightarrow\Catn{m+1}$ (\lk{theorem.A.3.10}{Theorem\nobreakspace A.3.10\null }), we have $[k]\times_{\pi_r,c_1}\{0\}\simeq[r-1]$ and $[k]\times_{\pi_r,c_1}\{1\}\simeq[k-r]$, so Step~0 yields
\[
  \eta_r^*(\{0\})\simeq P(D_1,\ldots,D_{r-1}),
  \qquad
  \eta_r^*(\{1\})\simeq P(D_{r+1},\ldots,D_k).
\]
By \lk{section*.3084}{Proposition\nobreakspace A.3.21\null \nobreakspace\textup{{\textup  {(ii)}}\null }} applied to $\eta_r\colon Q_r\to c_1$, the base-change functor $\eta_r^*$ preserves small colimits, so $\eta_r^*(\partial c_1)\simeq P(D_1,\ldots,D_{r-1})\amalg P(D_{r+1},\ldots,D_k)$.
By naturality of pullback along $P(D_1,\ldots,D_k)\to[k]$, the restriction of $\phi_k$ to $L_-\amalg L_+$ is $\phi_{r-1}\amalg\phi_{k-r}$.
By the induction hypothesis, $\phi_{r-1}\amalg\phi_{k-r}\colon L_-\amalg L_+\xrightarrow{\simeq}\eta_r^*(\partial c_1)$ is an equivalence, so $\phi_k$ defines a natural transformation of functors $\Catn{m}\to(\Catn{m+1})_{(L_-\amalg L_+)/}$ in the variable $D_r$.
Both functors preserve small colimits in $D_r$:
\begin{enumerate}[label=\textup{(\arabic*)}]
  \item $D_r\mapsto L(D_1,\ldots,D_k)\simeq(L_-\amalg L_+)\amalg_{\partial c_1}\Sigma D_r$ is the composite of the left adjoint $\Sigma\colon\Catn{m}\to(\Catn{m+1})_{\partial c_1/}$ (\lk{section*.337}{Lemma\nobreakspace 4.1.2\null \nobreakspace\textup{{\textup  {(ii)}}\null }}) with cobase change along $\partial c_1\to L_-\amalg L_+$;
  \item $D_r\mapsto\eta_r^*(\Sigma D_r)$ factors as
  \[
    \Catn{m}
    \xrightarrow{\ \Sigma\ }
    \bigl((\Catn{m+1})_{/c_1}\bigr)_{\partial c_1/}
    \xrightarrow{\ (\eta_r^*)_{\partial c_1/}\ }
    \bigl((\Catn{m+1})_{/Q_r}\bigr)_{\eta_r^*(\partial c_1)/}
    \longrightarrow
    (\Catn{m+1})_{\eta_r^*(\partial c_1)/}.
  \]
  The first and third functors preserve small colimits because overcategory projections create small colimits (\cite[{Proposition~7.1.4.26, \href{https://kerodon.net/tag/02KB}{Tag\nobreakspace 02KB}}]{Lur18}, \cite[{Corollary~7.1.4.27, \href{https://kerodon.net/tag/02KC}{Tag\nobreakspace 02KC}}]{Lur18}).
  The middle functor preserves small colimits: extending a small diagram in $((\Catn{m+1})_{/c_1})_{\partial c_1/}$ by the initial object $\id_{\partial c_1}$ changes neither its colimit nor that of its image, the extended diagram is weakly contractible, the undercategory projections are left fibrations \cite[{Proposition~4.3.6.1, \href{https://kerodon.net/tag/018F}{Tag\nobreakspace 018F}}]{Lur18} and so preserve and detect colimits of weakly contractible diagrams (\cite[{Corollary~7.1.7.5, \href{https://kerodon.net/tag/02KT}{Tag\nobreakspace 02KT}}]{Lur18}, \cite[{Proposition~4.4.2.11, \href{https://kerodon.net/tag/019K}{Tag\nobreakspace 019K}}]{Lur18}, \cite[{Proposition~7.1.4.21, \href{https://kerodon.net/tag/02K6}{Tag\nobreakspace 02K6}}]{Lur18}), and $\eta_r^*$ preserves small colimits.
\end{enumerate}
Because the projection $(\Catn{m+1})_{(L_-\amalg L_+)/}\to\Catn{m+1}$ detects equivalences, the full subcategory of objects $D_r\in\Catn{m}$ on which $\phi_k$ is an equivalence is closed under small colimits.
Applying \lk{section*.3083}{Proposition\nobreakspace A.3.21\null \nobreakspace\textup{{\textup  {(i)}}\null }} sequentially to $D_1,\ldots,D_k$ reduces the claim to the case in which for every $1\leq r\leq k$ there exists $0\leq a_r\leq m$ with $D_r=c_{a_r}$.

\emph{Step~3: $\phi_k(c_{a_1},\ldots,c_{a_k})$ is an isomorphism in $\Gaunt_{m+1}$.}
Fix $0\leq a_1,\ldots,a_k\leq m$ and set $D_r=c_{a_r}$ for $1\leq r\leq k$.
Applying $\Luniv\circ\Lseg_{\Theta_{m+1}}$ (\lk{notation.5.3.6}{Notation\nobreakspace 5.3.6\null }) to the binary-partition maps of \lk{definition.5.3.1}{Definition\nobreakspace 5.3.1\null } at $s=0$ via \lk{proposition.A.3.17}{Proposition\nobreakspace A.3.17\null } and \lk{proposition.A.3.18}{Proposition\nobreakspace A.3.18\null } identifies $L(c_{a_1},\ldots,c_{a_k})=c_{a_1+1}\amalg_{c_0}\cdots\amalg_{c_0}c_{a_k+1}$ with the globular sum $([k];c_{a_1},\ldots,c_{a_k})\in\Theta_{m+1}\hookrightarrow\Gaunt_{m+1}$.
Meanwhile, $P(c_{a_1},\ldots,c_{a_k})=[k]\times_{(c_1)^k}\prod_{r=1}^k c_{a_r+1}$ is a limit of $0$-truncated objects, so it is $0$-truncated \cite[{Corollary~7.3.8.7, \href{https://kerodon.net/tag/06TJ}{Tag\nobreakspace 06TJ}}]{Lur18}, hence lies in $\Gaunt_{m+1}$ (\lk{theorem.A.3.10}{Theorem\nobreakspace A.3.10\null }) and is computed as the strict pullback in $\Gaunt_{m+1}$.
In $\Gaunt_{m+1}$, both $([k];c_{a_1},\ldots,c_{a_k})$ and $[k]\times_{(c_1)^k}\prod_{r=1}^k c_{a_r+1}$ (\lk{lemma.4.1.5}{Lemma\nobreakspace 4.1.5\null }) have object set $\{0,\ldots,k\}$; for all $0\leq a,b\leq k$, their hom category from $a$ to $b$ is empty when $a>b$ and equals $\prod_{r=a+1}^b c_{a_r}$ with concatenation composition when $a\leq b$ \cite[{Definition~6.1}]{BSP21}.
The functor $\phi_k(c_{a_1},\ldots,c_{a_k})$ induces the identity on objects and on every hom category, hence is an isomorphism in $\Gaunt_{m+1}$ and an equivalence in $\Catn{m+1}$.

\emph{Assertion~\lk{section*.945}{\textup{{\textup  {(ii)}}\null }}.}
Let $0\leq a,b\leq k$.
By~\lk{section*.944}{\textup{{\textup  {(i)}}\null }} and limit preservation of $\Hom_{(-)}(a,b)$ (\lk{section*.337}{Lemma\nobreakspace 4.1.2\null \nobreakspace\textup{{\textup  {(ii)}}\null }}),
\[
  \Hom_{L(D_1,\ldots,D_k)}(a,b)
  \;\simeq\;
  \Hom_{[k]}(a,b)\mathop{\times}_{\prod_{r=1}^k\Hom_{c_1}(\pi_r(a),\pi_r(b))}\prod_{r=1}^k\Hom_{\Sigma D_r}\bigl(\pi_r(a),\pi_r(b)\bigr).
\]
When $a>b$, we have $\Hom_{[k]}(a,b)=\varnothing$ and hence $\Hom_{L(D_1,\ldots,D_k)}(a,b)=\varnothing$.
When $a\leq b$, we have $\Hom_{[k]}(a,b)\simeq\{\bullet\}$ and $\Hom_{c_1}(\pi_r(a),\pi_r(b))\simeq\{\bullet\}$, while \lk{proposition.4.1.4}{Proposition\nobreakspace 4.1.4\null } gives $\Hom_{\Sigma D_r}(\pi_r(a),\pi_r(b))\simeq D_r$ for $a<r\leq b$ and $\{\bullet\}$ otherwise, so $\Hom_{L(D_1,\ldots,D_k)}(a,b)\simeq\prod_{r=a+1}^b D_r$.

Now assume $D_1,\ldots,D_k\in\Gaunt_m$.
Fix $1\leq r\leq k$.
Then $\Map(c_0,\Sigma D_r)\simeq\{-,+\}$ is $0$-truncated, and for every $1\leq j\leq m+1$, every fibre of $\Map(c_j,\Sigma D_r)\to\{-,+\}^2$ is $\Map(c_{j-1},D_r)$, $\ast$, or $\varnothing$ (\lk{section*.337}{Lemma\nobreakspace 4.1.2\null \nobreakspace\textup{{\textup  {(ii)}}\null }}, \lk{proposition.4.1.4}{Proposition\nobreakspace 4.1.4\null }, \lk{lemma.4.1.5}{Lemma\nobreakspace 4.1.5\null }), hence $0$-truncated (\lk{theorem.A.3.10}{Theorem\nobreakspace A.3.10\null }).
By \lk{section*.3083}{Proposition\nobreakspace A.3.21\null \nobreakspace\textup{{\textup  {(i)}}\null }} and closure of $0$-truncated spaces under small limits \cite[{Corollary~7.3.8.7, \href{https://kerodon.net/tag/06TJ}{Tag\nobreakspace 06TJ}}]{Lur18}, for every $Z\in\Catn{m+1}$ the space $\Map(Z,\Sigma D_r)$ is $0$-truncated, so $\Sigma D_r$ is $0$-truncated and therefore $\Sigma D_r\in\Gaunt_{m+1}$ by \lk{theorem.A.3.10}{Theorem\nobreakspace A.3.10\null }.
Hence $L(D_1,\ldots,D_k)\simeq P(D_1,\ldots,D_k)$ is a limit of $0$-truncated objects, so it is $0$-truncated \cite[{Corollary~7.3.8.7, \href{https://kerodon.net/tag/06TJ}{Tag\nobreakspace 06TJ}}]{Lur18}; it therefore lies in the reflective subcategory $\Gaunt_{m+1}$ (\lk{theorem.A.3.10}{Theorem\nobreakspace A.3.10\null }) and agrees with the strict $\circ_0$-spine pushout in $\Gaunt_{m+1}$.

\emph{Assertion~\lk{section*.946}{\textup{{\textup  {(iii)}}\null }}.}
The morphism $(\pi_1,\ldots,\pi_k)\colon[k]\to(c_1)^k$ in $\Gaunt_{m+1}$ is injective on objects and on morphism sets, hence is a monomorphism in $\Gaunt_{m+1}$.
Since $\Gaunt_{m+1}\hookrightarrow\Catn{m+1}$ preserves limits (\lk{theorem.A.3.10}{Theorem\nobreakspace A.3.10\null }), its diagonal is an equivalence in $\Catn{m+1}$, so $(\pi_1,\ldots,\pi_k)$ is a monomorphism in $\Catn{m+1}$.
Because monomorphisms are stable under base change, the projection $P(D_1,\ldots,D_k)\to\prod_{r=1}^k\Sigma D_r$ is a monomorphism, and composing with the equivalence $\phi_k$ of~\lk{section*.944}{\textup{{\textup  {(i)}}\null }} proves the first claim.
The formula for the restriction of $\pr_s\circ\phi_k$ to $\Sigma D_r$ follows from the computation of $\pi_s\circ e_r$ in~\lk{section*.944}{\textup{{\textup  {(i)}}\null }} together with $P(D_1,\ldots,D_k)\times_{[k],e_r}[1]\simeq\Sigma D_r$.
\end{proof}

\begin{construction}[Cancellation diagrams on $\Theta_m$]
\label{con:actnec-cancellation-diagrams}
For $m\geq1$ we define objects $\overline{\operatorname{Cancel}}_m^{\Theta}(\theta)$ of $\Catn{m+1}$, functors $\overline{\operatorname{Cancel}}_m^{\Theta}(\alpha)$, and maps
\[
  \overline{j}_+\colon\iota(\theta)\to\overline{\operatorname{Cancel}}_m^{\Theta}(\theta),
  \qquad
  \overline{j}_-\colon\iota(\theta^{\opd{m}})\to\overline{\operatorname{Cancel}}_m^{\Theta}(\theta)
\]
for the objects $\theta$ and the morphisms $\alpha$ of $\Theta_m$, by induction on $m$.
\begin{enumerate}[label=\textup{(\arabic*)}]
  \item\ilb{item:actnec-cancellation-diagrams-one}
  For $[q]\in\Theta_1=\Delta$, set $\overline{\operatorname{Cancel}}_1^{\Theta}([q])=\Free K_q$ (\lk{definition.8.6.1}{Definition\nobreakspace 8.6.1\null }).
  Both inclusions fix the vertices, $\overline{j}_+$ sends $e_j\mapsto e_j$, and $\overline{j}_-$ sends $e_j^{\op}\mapsto\bar e_j$.

  For $0\leq a\leq b\leq p$ define in $\Free K_p$ the paths
  \[
    E_{a,b}=e_b\circ_0\cdots\circ_0 e_{a+1}\colon a\to b,
    \qquad
    \bar E_{a,b}=\bar e_{a+1}\circ_0\cdots\circ_0\bar e_b\colon b\to a,
  \]
  both equal to $1_a$ when $a=b$.
  Define $\kappa_{a,b}\colon E_{a,b}\circ_0\bar E_{a,b}\Rightarrow1_b$ by $\kappa_{a,a}=1_{1_a}$ and, for $a<b$,
  \[
    \kappa_{a,b}=\kappa_b\circ_1\bigl(1_{e_b}\circ_0\kappa_{a,b-1}\circ_0 1_{\bar e_b}\bigr).
  \]
  For $\alpha\colon[q]\to[p]$ in $\Delta$, the functor $\overline{\operatorname{Cancel}}_1^{\Theta}(\alpha)$ sends each vertex $r$ to $\alpha(r)$ and, for $1\leq j\leq q$ with $a=\alpha(j-1)$ and $b=\alpha(j)$,
  \[
    e_j\longmapsto E_{a,b},
    \qquad
    \bar e_j\longmapsto\bar E_{a,b},
    \qquad
    \kappa_j\longmapsto\kappa_{a,b}.
  \]
  \item\ilb{item:actnec-cancellation-diagrams-step}
  For $\theta=[k;\theta_1,\ldots,\theta_k]\in\Theta_m=\Delta\wr\Theta_{m-1}$ (\lk{proposition.A.3.15}{Proposition\nobreakspace A.3.15\null }), set
  \[
    \overline{\operatorname{Cancel}}_m^{\Theta}(\theta)
    =\Sigma\overline{\operatorname{Cancel}}_{m-1}^{\Theta}(\theta_1)
     \mathop{\amalg}_{c_0}\cdots\mathop{\amalg}_{c_0}
     \Sigma\overline{\operatorname{Cancel}}_{m-1}^{\Theta}(\theta_k),
  \]
  which is $c_0$ when $k=0$, with vertices $0,\ldots,k$.
  The inclusions $\overline{j}_\pm$ fix the vertices and are $\Sigma\overline{j}_\pm$ on each summand.

  Let $\alpha=(\alpha_0;\{\alpha_{i,r}\})\colon\theta\to\theta'=[k';\theta'_1,\ldots,\theta'_{k'}]$ be a morphism, with $\alpha_0\colon[k]\to[k']$ and $\alpha_{i,r}\colon\theta_i\to\theta'_r$ for $\alpha_0(i-1)<r\leq\alpha_0(i)$.
  The functor $\overline{\operatorname{Cancel}}_m^{\Theta}(\alpha)$ sends each vertex $i$ to $\alpha_0(i)$.
  On the $i$-th summand it is the transpose (\lk{definition.4.1.3}{Definition\nobreakspace 4.1.3\null }) of the functor
  \[
    \begin{aligned}
      \bigl(\overline{\operatorname{Cancel}}_{m-1}^{\Theta}(\alpha_{i,r})\bigr)_r\colon
      \overline{\operatorname{Cancel}}_{m-1}^{\Theta}(\theta_i)
      &\longrightarrow\prod_{r=\alpha_0(i-1)+1}^{\alpha_0(i)}\overline{\operatorname{Cancel}}_{m-1}^{\Theta}(\theta'_r)\\
      &\simeq\Hom_{\overline{\operatorname{Cancel}}_m^{\Theta}(\theta')}\bigl(\alpha_0(i-1),\alpha_0(i)\bigr)
    \end{aligned}
  \]
  (\lk{section*.945}{Lemma\nobreakspace 8.6.5\null \nobreakspace\textup{{\textup  {(ii)}}\null }}).
\end{enumerate}
\end{construction}

\begin{lemma}[Cancellation diagrams on $\Theta_m$ are strictly functorial]
\label{lem:actnec-cancellation-diagrams-well-defined}
For every $m\geq1$, \lk{construction.8.6.6}{Construction\nobreakspace 8.6.6\null } defines a strict functor $\overline{\operatorname{Cancel}}_m^{\Theta}\colon\Theta_m\to\Gaunt_{m+1}\hookrightarrow\Catn{m+1}$ and strict inert natural transformations $\overline{j}_+\colon\iota\Rightarrow\overline{\operatorname{Cancel}}_m^{\Theta}$ and $\overline{j}_-\colon\iota((-)^{\opd{m}})\Rightarrow\overline{\operatorname{Cancel}}_m^{\Theta}$ in $\Fun(\Theta_m,\Gaunt_{m+1})$ restricting to $\id_{\iota^2}$ on $\Theta_{m-1}\hookrightarrow\Theta_m$.
\end{lemma}
\begin{proof}[prf:actnec-cancellation-diagrams-well-defined]
Write $C_m=\overline{\operatorname{Cancel}}_m^{\Theta}$.

\emph{Step~1: $C_1$ is a strict functor.}
For $q\geq0$, the computad $K_q$ is pasting (\lk{section*.937}{Lemma\nobreakspace 8.6.2\null \nobreakspace\textup{{\textup  {(ii)}}\null }}).
Hence $\Free K_q$ is the free strict $2$-category on the generators of \lk{definition.8.6.1}{Definition\nobreakspace 8.6.1\null } (\lk{section*.549}{Theorem\nobreakspace 6.1.12\null \nobreakspace\textup{{\textup  {(ii)}}\null }}).
It is gaunt by \lk{section*.533}{Lemma\nobreakspace 6.1.3\null \nobreakspace\textup{{\textup  {(iv)}}\null }}, and we regard gaunt categories as objects of $\Catn{2}$ through \lk{theorem.A.3.10}{Theorem\nobreakspace A.3.10\null }.
Let $\alpha\colon[q]\to[p]$.
By induction on $b-a$, the source of $\kappa_{a,b}$ is $E_{a,b}\circ_0\bar E_{a,b}$ and its target is $1_b$.
Thus the images prescribed in \lk{section*.948}{Construction\nobreakspace 8.6.6\null \nobreakspace\textup{{\textup  {(1)}}\null }} respect the boundaries of the generators, and they define a unique strict functor $C_1(\alpha)$ (\lk{definition.6.1.2}{Definition\nobreakspace 6.1.2\null }).

For $a\leq d\leq b$ we have
\begin{equation}\label{eq:actnec-nested-cancellation-cut}
  \kappa_{a,b}=\kappa_{d,b}\circ_1\bigl(1_{E_{d,b}}\circ_0\kappa_{a,d}\circ_0 1_{\bar E_{d,b}}\bigr).
\end{equation}
This follows by induction on $b-d$ from the definition of $\kappa_{a,b}$, since whiskering preserves $\circ_1$ and identities.

Let $\beta\colon[p]\to[p']$.
The functor $C_1(\beta)$ sends $E_{a,b}$ and $\bar E_{a,b}$ to $E_{\beta(a),\beta(b)}$ and $\bar E_{\beta(a),\beta(b)}$ by concatenation.
It sends $\kappa_{a,b}$ to $\kappa_{\beta(a),\beta(b)}$ by induction on $b-a$.
The case $a=b$ is clear, and the inductive step is \lk{equation.8.2}{Equation\nobreakspace 8.2\null } in $\Free K_{p'}$ with $d=\beta(b-1)$.
Hence $C_1(\beta)\circ C_1(\alpha)$ and $C_1(\beta\circ\alpha)$ agree on vertices and on all generators.
Since $\kappa_{j-1,j}=\kappa_j$, also $C_1(\id)=\id$.

\emph{Step~2: the inclusions at $m=1$.}
Consider the two subcomputads of $K_q$ that contain all vertices and no $2$-generators, the first with the edges $e_j$ and the second with the edges $\bar e_j$.
Both are pasting by \lk{proposition.6.1.17}{Proposition\nobreakspace 6.1.17\null }.
They are chains of $q$ edges, so their free categories are $\iota([q])$ and $\iota([q]^{\op})$, and $\overline{j}_+$ and $\overline{j}_-$ are the realizations of the two inclusions of computads.
Hence $\overline{j}_\pm$ are inert (\lk{theorem.2.6.2}{Theorem\nobreakspace 2.6.2\null }).
They are strictly natural because $C_1(\alpha)$ sends $e_j$ and $\bar e_j$ to the paths $E_{a,b}$ and $\bar E_{a,b}$.
For $q=0$ both are $\id_{c_0}$.

\emph{Step~3: spines of suspensions of a strict functor.}
Let $m\geq2$ and let $F\colon\Theta_{m-1}\to\Gaunt_m$ be a strict functor.
For $\theta=[k;\theta_1,\ldots,\theta_k]\in\Theta_m$, let $W(F)(\theta)$ be the spine of $\Sigma F(\theta_1),\ldots,\Sigma F(\theta_k)$, which is $c_0$ when $k=0$.
By \lk{section*.945}{Lemma\nobreakspace 8.6.5\null \nobreakspace\textup{{\textup  {(ii)}}\null }} it is gaunt, is the strict spine pushout, and has
\[
  \Hom_{W(F)(\theta)}(a,b)=\prod_{a<i\leq b}F(\theta_i)
  \qquad(0\leq a\leq b\leq k),
\]
with empty homs for $a>b$.
Composition in the fibre product of \lk{section*.944}{Lemma\nobreakspace 8.6.5\null \nobreakspace\textup{{\textup  {(i)}}\null }} is componentwise, and for each $i$ at most one of two composable arrows has a component in $F(\theta_i)$.
Thus composition concatenates the lists of components, and every arrow is the composite of its components in the adjacent homs $\Hom(i-1,i)=F(\theta_i)$.
By the pushout and the adjunction of \lk{definition.4.1.3}{Definition\nobreakspace 4.1.3\null }, a strict functor out of $W(F)(\theta)$ amounts to the images of the vertices together with a strict functor on each adjacent hom.

For $\alpha\colon\theta\to\theta'$ define $W(F)(\alpha)$ by the formulas of \lk{section*.949}{Construction\nobreakspace 8.6.6\null \nobreakspace\textup{{\textup  {(2)}}\null }} with $F$ in place of $C_{m-1}$.
Since it preserves composition, its component at $\alpha_0(a)<r\leq\alpha_0(b)$ on $\Hom(a,b)$ is $F(\alpha_{i,r})\circ\pr_i$, where $i$ is the unique index with $\alpha_0(i-1)<r\leq\alpha_0(i)$.
Also $W(F)(\id)=\id$.
Let $\beta\colon\theta'\to\theta''$ be a further morphism.
Both $W(F)(\beta)\circ W(F)(\alpha)$ and $W(F)(\beta\circ\alpha)$ send the vertex $i$ to $\beta_0\alpha_0(i)$.
On $\Hom(i-1,i)$, let $\beta_0\alpha_0(i-1)<s\leq\beta_0\alpha_0(i)$, and let $r$ be the unique index with $\beta_0(r-1)<s\leq\beta_0(r)$.
Then $\alpha_0(i-1)<r\leq\alpha_0(i)$, and the components at $s$ agree,
\[
  F(\beta_{r,s})\circ F(\alpha_{i,r})=F(\beta_{r,s}\circ\alpha_{i,r})=F\bigl((\beta\circ\alpha)_{i,s}\bigr),
\]
by the composition rule of the wreath product (\lk{proposition.A.3.15}{Proposition\nobreakspace A.3.15\null }).
Hence $W(F)\colon\Theta_m\to\Gaunt_{m+1}$ is a strict functor.

Let $\eta\colon F\Rightarrow G$ be a strict natural transformation.
Define $W(\eta)_\theta$ to fix the vertices and to be $\eta_{\theta_i}$ on $\Hom(i-1,i)$.
Naturality of $W(\eta)$ at $\alpha$ holds on vertices, and on the component of $\Hom(i-1,i)$ at $r$ it is the equation $G(\alpha_{i,r})\circ\eta_{\theta_i}=\eta_{\theta'_r}\circ F(\alpha_{i,r})$.

Suppose moreover that $\eta$ is objectwise inert.
For $k=0$ the map $W(\eta)_\theta$ is the identity.
For $k\geq1$, naturality in \lk{section*.944}{Lemma\nobreakspace 8.6.5\null \nobreakspace\textup{{\textup  {(i)}}\null }} identifies it with the map
\[
  [k]\mathop{\times}_{(c_1)^k}\prod_{i=1}^k\Sigma F(\theta_i)
  \longrightarrow
  [k]\mathop{\times}_{(c_1)^k}\prod_{i=1}^k\Sigma G(\theta_i),
\]
which is the base change of $\prod_i\Sigma\eta_{\theta_i}$ along the projection of the target to $\prod_i\Sigma G(\theta_i)$.
The maps $\Sigma\eta_{\theta_i}$ are inert by \lk{proposition.4.1.8}{Proposition\nobreakspace 4.1.8\null }, so $W(\eta)_\theta$ is inert by \lk{section*.85}{Proposition\nobreakspace 1.2.15\null \nobreakspace\textup{{\textup  {(iii)}}\null }}.

\emph{Step~4: $m\geq2$.}
Assume the lemma in dimension $m-1$.
By \lk{section*.949}{Construction\nobreakspace 8.6.6\null \nobreakspace\textup{{\textup  {(2)}}\null }} we have $C_m=W(C_{m-1})$, so $C_m$ is a strict functor into $\Gaunt_{m+1}$.
The wreath product describes $\theta$ itself as the spine of the $\Sigma\theta_i$, with the same action of morphisms (\lk{proposition.A.3.15}{Proposition\nobreakspace A.3.15\null }).
Hence $\iota=W(\iota)$.
Since $m\geq2$, reversal in direction $m$ preserves the order of $\circ_0$ and acts on each summand by $(\Sigma\theta_i)^{\opd{m}}=\Sigma(\theta_i^{\opd{m-1}})$ (\lk{section*.359}{Proposition\nobreakspace 4.2.2\null \nobreakspace\textup{{\textup  {(iii)}}\null }}, \lk{section*.360}{Proposition\nobreakspace 4.2.2\null \nobreakspace\textup{{\textup  {(iv)}}\null }}).
Hence $\iota((-)^{\opd{m}})=W\bigl(\iota((-)^{\opd{m-1}})\bigr)$.
Under these identifications $\overline{j}_\pm=W(\overline{j}_\pm)$, so both inclusions are strictly natural and inert by Step~3 and induction.
If $\theta$ and $\alpha$ lie in $\Theta_{m-1}$, then all $\theta_i$ and $\alpha_{i,r}$ lie in $\Theta_{m-2}$.
There both inclusions are identities by induction, and for $m=2$ by Step~2.
Hence $\overline{j}_\pm$ restrict to $\id_{\iota^2}$ on $\Theta_{m-1}$.
\end{proof}

\begin{proposition}[Underlying cancellation preserves free categories, molecules, and composites]
\label{prop:actnec-underlying-cancel-properties}
Let $m\geq1$, and let $(\overline{\operatorname{Cancel}}_m^{\Theta})^*\colon\Seg(\Theta_{m+1})\to\Seg(\Theta_m)$ be the restriction functor given by $((\overline{\operatorname{Cancel}}_m^{\Theta})^*X)(\theta)=\Map_{\Seg(\Theta_{m+1})}(N_{\Theta_{m+1}}(\overline{\operatorname{Cancel}}_m^{\Theta}(\theta)),X)$ (\lk{lemma.8.6.7}{Lemma\nobreakspace 8.6.7\null }).
Then $(\overline{\operatorname{Cancel}}_m^{\Theta})^*$ admits a left adjoint $\operatorname{Cancel}_m^{\Seg}\colon\Seg(\Theta_m)\to\Seg(\Theta_{m+1})$ whose restriction under $N_{\Theta_m}$ and $N_{\Theta_{m+1}}$ (\lk{proposition.A.3.17}{Proposition\nobreakspace A.3.17\null }) is a functor $\overline{\operatorname{Cancel}}_m\colon\Free_m\to\Free_{m+1}$ satisfying:
\begin{enumerate}[label=\textup{(\roman*)}]
  \item\ilb{item:actnec-underlying-cancel-properties-free}
  $\overline{\operatorname{Cancel}}_m$ fixes $(-)_{\leq m-1}$, preserves inert maps, active maps, atoms, and computad colimits, is extendable (\lk{definition.8.2.10}{Definition\nobreakspace 8.2.10\null }), and lifts to a colimit-preserving functor $\overline{\operatorname{Cancel}}_m\colon\Cpd_m\to\Cpd_{m+1}$ fixing $K_{\leq m-1}$, doubling $\Gen_m(K)$ into $e\colon s(e)\to t(e)$ and $e^{\op}\colon t(e)\to s(e)$, and setting $\Gen_{m+1}(\overline{\operatorname{Cancel}}_m K)\simeq\Gen_m(K)$ with cells $\kappa_e\colon e\circ_{m-1}e^{\op}\to 1_{t(e)}$.
  \item\ilb{item:actnec-underlying-cancel-properties-molecules}
  Writing $q_{c_m}\colon c_{m+1}\actto\overline{\operatorname{Cancel}}_m^{\Theta}(c_m)$ for the active mark of the $(m+1)$-atom $\overline{\operatorname{Cancel}}_m^{\Theta}(c_m)$, the mark $q_W=\overline{\operatorname{Cancel}}_m(p_W)\circ q_{c_m}$ on each $(W,p_W)\in\Mol_m$ is active.
  With these marks $\overline{\operatorname{Cancel}}_m$ restricts to a functor $\Mol_m\to\Mol_{m+1}$, and for $W\in\Mol_m$ and $U\in\Mol_{m-1}$ it satisfies
  \begin{equation}\label{eq:actnec-cancel-identities}
    \begin{equations*}[rL][t]
      \partial_m^-\overline{\operatorname{Cancel}}_m(W)&\simeq W\circ_{m-1}W^{\opd{m}},\\
      \partial_m^+\overline{\operatorname{Cancel}}_m(W)&\simeq J_{m-1}^m(\partial_{m-1}^+W),\\
      \overline{\operatorname{Cancel}}_m(J_{m-1}^m U)&\simeq J_{m-1}^{m+1}U,\\
      \overline{\operatorname{Cancel}}_m(W_2\circ_r W_1)&\simeq\overline{\operatorname{Cancel}}_m(W_2)\circ_r\overline{\operatorname{Cancel}}_m(W_1),\\
      \overline{\operatorname{Cancel}}_m(W_2\circ_{m-1}W_1)&\simeq\overline{\operatorname{Cancel}}_m(W_2)\circ_m\bigl(1_{W_2}\circ_{m-1}\overline{\operatorname{Cancel}}_m(W_1)\circ_{m-1}1_{W_2^{\opd{m}}}\bigr).
    \end{equations*}
  \end{equation}
  Here the fourth line holds for $0\leq r<m-1$ and every pair $(W_1,W_2)\in\Mol_m\times_{\Mol_r}\Mol_m$, and the fifth line holds for every pair $(W_1,W_2)\in\Mol_m\times_{\Mol_{m-1}}\Mol_m$ (\lk{definition.3.2.4}{Definition\nobreakspace 3.2.4\null }).
  \item\ilb{item:actnec-underlying-cancel-properties-inclusions}
  The inclusions $\overline{j}_+,\overline{j}_-$ of \lk{lemma.8.6.7}{Lemma\nobreakspace 8.6.7\null } extend along left adjoints to objectwise-inert natural transformations in $\Fun(\Free_m,\Catn{m+1})$,
  \[
    \overline{j}_+\colon\iota\Longrightarrow\overline{\operatorname{Cancel}}_m,
    \qquad
    \overline{j}_-\colon\iota\bigl((-)^{\opd{m}}\bigr)\Longrightarrow\overline{\operatorname{Cancel}}_m.
  \]
  Letting $\delta\colon(-)^{\opd{m}}\circ\iota\xrightarrow{\simeq}\iota$ be the duality equivalence on $\Catn{m-1}$ of \lk{definition.4.2.1}{Definition\nobreakspace 4.2.1\null } and \lk{lemma.4.2.3}{Lemma\nobreakspace 4.2.3\null }, their restrictions to $\Free_{m-1}$ are natural equivalences satisfying
  \[
    \overline{j}_+\big|_{\Free_{m-1}}
    \;\simeq\;
    \overline{j}_-\big|_{\Free_{m-1}}\circ\iota(\delta^{-1})
    \qquad\text{in }\Fun(\Free_{m-1},\Catn{m+1}).
  \]
\end{enumerate}
\end{proposition}
\begin{proof}[prf:actnec-underlying-cancel-properties]
\emph{Step~1: $\operatorname{Cancel}_m^{\Seg}$ restricts to $\overline{\operatorname{Cancel}}_m\colon\Free_m\to\Free_{m+1}$.}
Write $T_m=N_{\Theta_{m+1}}\circ\overline{\operatorname{Cancel}}_m^{\Theta}\colon\Theta_m\to\Seg(\Theta_{m+1})$ (\lk{lemma.8.6.7}{Lemma\nobreakspace 8.6.7\null }, \lk{proposition.A.3.17}{Proposition\nobreakspace A.3.17\null }).
For every binary partition in \lk{definition.5.3.1}{Definition\nobreakspace 5.3.1\null }, we show by induction on $m$ that $\overline{\operatorname{Cancel}}_m^{\Theta}$ sends its square of shapes to the realization of a pushout in $\Cpd_{m+1}$.

If $m=1$, then $s=0$ and the two interval inclusions send each vertex and each generator to its corresponding index by \lk{section*.948}{Construction\nobreakspace 8.6.6\null \nobreakspace\textup{{\textup  {(1)}}\null }}.
For a partition of $[q]$ at $r$, the left and right blocks of $K_q$ share only the vertex $r$.
Each generator $e_j,\bar e_j,\kappa_j$ and its attaching data belongs to the block containing the interval $[j-1,j]$ (\lk{definition.8.6.1}{Definition\nobreakspace 8.6.1\null }).
Thus the cocone identifies $K_q$ with $K_r\amalg_{\Gen(c_0)}K_{q-r}$ in $\Cpd_2$ by \lk{lemma.2.1.7}{Lemma\nobreakspace 2.1.7\null }.

If $m\geq2$ and $s=0$, the two interval inclusions identify the two subspines in the formula of \lk{section*.949}{Construction\nobreakspace 8.6.6\null \nobreakspace\textup{{\textup  {(2)}}\null }}.
By induction every inner label of the spine is free, so its suspension is free (\lk{proposition.4.1.10}{Proposition\nobreakspace 4.1.10\null }).
The two endpoints of the suspension are its object generators (\lk{section*.346}{Proposition\nobreakspace 4.1.9\null \nobreakspace\textup{{\textup  {(iii)}}\null }}), so their inclusions are inert (\lk{theorem.2.6.2}{Theorem\nobreakspace 2.6.2\null }).
Consequently the spine is the realization of the corresponding iterated pushout of computads along the shared vertices.
Pasting the two subspine pushouts at the partition vertex gives the asserted pushout (\lk{lemma.2.1.7}{Lemma\nobreakspace 2.1.7\null }, \cite[{Proposition~7.6.2.40, \href{https://kerodon.net/tag/03FZ}{Tag\nobreakspace 03FZ}}]{Lur18}).

If $s>0$, the defining formulas for cancellation on objects and morphisms identify the image square with the suspension of the image of the binary partition in dimension $m-1$ with suspension index $s-1$ (\lk{section*.949}{Construction\nobreakspace 8.6.6\null \nobreakspace\textup{{\textup  {(2)}}\null }}, \lk{lemma.8.6.7}{Lemma\nobreakspace 8.6.7\null }).
Suspension preserves pushouts as a left adjoint into bipointed categories, and their forgetful functor creates pushouts (\lk{definition.4.1.3}{Definition\nobreakspace 4.1.3\null }, \lk{lemma.4.1.6}{Lemma\nobreakspace 4.1.6\null }).
The suspended square has free vertices and inert arrows (\lk{proposition.4.1.10}{Proposition\nobreakspace 4.1.10\null }, \lk{proposition.4.1.8}{Proposition\nobreakspace 4.1.8\null }).
It is therefore the realization of a pushout in $\Cpd_{m+1}$, since the free functor on computad maps preserves pushouts and reflects equivalences (\lk{lemma.2.1.7}{Lemma\nobreakspace 2.1.7\null }, \lk{theorem.2.6.2}{Theorem\nobreakspace 2.6.2\null }).

By \lk{section*.523}{Theorem\nobreakspace 5.3.28\null \nobreakspace\textup{{\textup  {(iv)}}\null }}, $T_m$ takes each of these squares to a pushout in $\Seg(\Theta_{m+1})$.
Thus $X\mapsto\Map_{\Seg(\Theta_{m+1})}(T_m(-),X)$ defines $(\overline{\operatorname{Cancel}}_m^{\Theta})^*\colon\Seg(\Theta_{m+1})\to\Seg(\Theta_m)$.

Every cancelled shape is free on a finite computad, by the construction from the finite $K_q$ by suspensions and spine pushouts (\lk{construction.8.6.6}{Construction\nobreakspace 8.6.6\null }, \lk{lemma.2.1.9}{Lemma\nobreakspace 2.1.9\null } for $c_0$).
Representable nerves are compact in $\Seg(\Theta_{m+1})$ since its finite-limit Segal conditions make filtered colimits pointwise (\lk{definition.5.3.1}{Definition\nobreakspace 5.3.1\null }).
The free category on a finite computad is built by finitely many categorical cell attachments, whose nerves are Segal pushouts (\lk{section*.941}{Lemma\nobreakspace 8.6.4\null \nobreakspace\textup{{\textup  {(i)}}\null }}).
By induction on dimension, the boundary of each attached globe has compact nerve, since it is free on a finite lower-dimensional computad (\lk{lemma.2.1.9}{Lemma\nobreakspace 2.1.9\null }).
Finite colimits of compact objects are compact, so every $T_m(\theta)$ is compact.
The mapping-space formula thus preserves small limits and filtered colimits.
Hence it admits a left adjoint $\operatorname{Cancel}_m^{\Seg}\colon\Seg(\Theta_m)\to\Seg(\Theta_{m+1})$ \cite[{Theorem~9.5.2.1, \href{https://kerodon.net/tag/06Q5}{Tag\nobreakspace 06Q5}}]{Lur18} satisfying
\[
  \operatorname{Cancel}_m^{\Seg}\bigl(y_{\Theta_m}(\theta)\bigr)\;\simeq\;N_{\Theta_{m+1}}\bigl(\overline{\operatorname{Cancel}}_m^{\Theta}(\theta)\bigr)
  \qquad(\theta\in\Theta_m).
\]
Let $j\colon\Theta_{m-1}\hookrightarrow\Theta_m$ and $j'\colon\Theta_{m-1}\hookrightarrow\Theta_{m+1}$ be the dimensional inclusions.
The colimit-preserving functors $\operatorname{Cancel}_m^{\Seg}j_!^{\Seg}$ and $(j')_!^{\Seg}$ agree on $\Theta_{m-1}$ by the formula on representables and the cancellation construction (\lk{construction.8.6.6}{Construction\nobreakspace 8.6.6\null }).
Thus they agree on $\Seg(\Theta_{m-1})$.
The adjunction mates of the nerve restrictions give
\[
  j_!^{\Seg}N_{\Theta_{m-1}}\longrightarrow N_{\Theta_m}\iota,
  \qquad
  (j')_!^{\Seg}N_{\Theta_{m-1}}\longrightarrow N_{\Theta_{m+1}}\iota^2.
\]
Both are equivalences on globes.
Their source and target functors preserve the coproducts and skeletal pushouts on lower free categories (\lk{section*.942}{Lemma\nobreakspace 8.6.4\null \nobreakspace\textup{{\textup  {(ii)}}\null }}), so both are equivalences on $\Free_{m-1}$ (\lk{section*.939}{Lemma\nobreakspace 8.6.3\null \nobreakspace\textup{{\textup  {(i)}}\null }}).
This identifies the lower-dimensional restriction of cancellation naturally with dimensional inclusion.
The skeletal pushout for a free $m$-category, read in Segal nerves (\lk{section*.941}{Lemma\nobreakspace 8.6.4\null \nobreakspace\textup{{\textup  {(i)}}\null }}), now shows that cancellation replaces every attached $m$-cell by the two $m$-cells $e,e^{\op}$ and the $(m+1)$-cell $\kappa$ of $\overline{\operatorname{Cancel}}_m^{\Theta}(c_m)$ with their prescribed attaching maps.
An inert map between free $m$-categories is a map of those attachments, over the inert map of lower skeleta, with the induced map of top generator spaces and its boundary homotopy (\lk{theorem.2.6.2}{Theorem\nobreakspace 2.6.2\null }).
Functoriality of the pushed-out cocones applies this generator-space map to the two copies indexing $e,e^{\op}$ and the one indexing $\kappa$.
The resulting map is inert by \lk{theorem.2.3.25}{Theorem\nobreakspace 2.3.25\null } in dimensions $m$ and $m+1$.
Thus full faithfulness of the restricted nerves (\lk{proposition.A.3.17}{Proposition\nobreakspace A.3.17\null }) gives the asserted functor on free categories and, by \lk{theorem.2.6.2}{Theorem\nobreakspace 2.6.2\null }, its lift $\overline{\operatorname{Cancel}}_m\colon\Cpd_m\to\Cpd_{m+1}$.
This lift preserves colimits since the Segal left adjoint and both free-nerve composites preserve them (\lk{section*.523}{Theorem\nobreakspace 5.3.28\null \nobreakspace\textup{{\textup  {(iv)}}\null }}) and the latter composites reflect equivalences.

\emph{Step~2: $\overline{j}_+$ and $\overline{j}_-$ extend to $\Free_m$ and agree on $\Free_{m-1}$~\lk{section*.953}{\textup{{\textup  {(iii)}}\null }}.}
Let $F\in\{\iota,\iota\circ(-)^{\opd{m}}\}$ be either functor $\Catn{m}\to\Catn{m+1}$.
Since $F$ restricts to $\Free_m\to\Free_{m+1}$ and preserves inert maps and computad colimits (\lk{section*.70}{Lemma\nobreakspace 1.1.29\null \nobreakspace\textup{{\textup  {(i)}}\null }}, \lk{section*.358}{Proposition\nobreakspace 4.2.2\null \nobreakspace\textup{{\textup  {(ii)}}\null }}), the same adjunction produces a left adjoint $L_F\colon\Seg(\Theta_m)\to\Seg(\Theta_{m+1})$ to restriction along $N_{\Theta_{m+1}}\circ F|_{\Theta_m}$.
Functoriality of $F$ yields natural maps $\Map_{\Catn{m}}(\theta,X)\to\Map_{\Catn{m+1}}(F\theta,FX)$, transposing to a natural transformation $\beta_X^F\colon L_F(N_{\Theta_m}X)\to N_{\Theta_{m+1}}(FX)$ that is an equivalence whenever $X\in\Theta_m$.
Both $L_F\circ N_{\Theta_m}$ and $N_{\Theta_{m+1}}\circ F$ preserve space-indexed coproducts and skeletal cell-attachment pushouts on $\Free_m$ (\lk{section*.942}{Lemma\nobreakspace 8.6.4\null \nobreakspace\textup{{\textup  {(ii)}}\null }}).
Thus \lk{section*.939}{Lemma\nobreakspace 8.6.3\null \nobreakspace\textup{{\textup  {(i)}}\null }} identifies $\beta^F$ as a natural equivalence on $\Free_m$.
Passing $\overline{j}_+$ and $\overline{j}_-$ on $\Theta_m$ to left adjoints and composing with $(\beta^F)^{-1}$ under full faithfulness of $N_{\Theta_{m+1}}$ (\lk{proposition.A.3.17}{Proposition\nobreakspace A.3.17\null }) yields natural transformations $\overline{j}_+\colon\iota\Rightarrow\overline{\operatorname{Cancel}}_m$ and $\overline{j}_-\colon\iota((-)^{\opd{m}})\Rightarrow\overline{\operatorname{Cancel}}_m$ in $\Fun(\Free_m,\Catn{m+1})$.

To compare their restrictions to $\Free_{m-1}$, let $j_{m-1}^m\colon\Theta_{m-1}\hookrightarrow\Theta_m$ be the inclusion.
The functors $(j_{m-1}^m)_!^{\Seg}\circ N_{\Theta_{m-1}}$ and $N_{\Theta_m}\circ\iota$ preserve the coproducts and pushouts of \lk{lemma.8.6.3}{Lemma\nobreakspace 8.6.3\null } by \lk{section*.942}{Lemma\nobreakspace 8.6.4\null \nobreakspace\textup{{\textup  {(ii)}}\null }}.
The comparison from the first functor to the second is an equivalence on representables, hence on $\Free_{m-1}$ (\lk{section*.939}{Lemma\nobreakspace 8.6.3\null \nobreakspace\textup{{\textup  {(i)}}\null }}).
This identifies $L_G\circ(j_{m-1}^m)_!^{\Seg}\simeq L_{G\circ j_{m-1}^m}$ naturally in $G\in\{\iota|_{\Theta_m},\,\iota((-)^{\opd{m}})|_{\Theta_m},\,\overline{\operatorname{Cancel}}_m^{\Theta}\}$ and identifies $\beta_{\iota Y}^F$ with $\beta_Y^{F\circ\iota}$.
By naturality of $\beta^{(-)}$ along $\iota\delta\colon\iota\circ(-)^{\opd{m}}\circ\iota\xrightarrow{\simeq}\iota^2$ on $\Catn{m-1}$, together with $\delta|_{\Theta_{m-1}}=\id$ and $\overline{j}_+|_{\Theta_{m-1}}=\overline{j}_-|_{\Theta_{m-1}}=\id_{\iota^2|_{\Theta_{m-1}}}$ in $\Fun(\Theta_{m-1},\Gaunt_{m+1})$, we obtain natural equivalences
\[
  \overline{j}_+\big|_{\Free_{m-1}}
  \;\simeq\;
  \overline{j}_-\big|_{\Free_{m-1}}\circ\iota(\delta^{-1})
  \colon\iota^2\xrightarrow{\ \simeq\ }\overline{\operatorname{Cancel}}_m\circ\iota
\]
in $\Fun(\Free_{m-1},\Catn{m+1})$.

\emph{Step~3: The inclusions are objectwise inert.}
Fix $X\in\Free_m$ and put $E=\Gen_m(X)$.
Write $F=\iota\circ F_0$, where $F_0$ is the identity or $(-)^{\opd{m}}$, and let $\overline{j}$ be the corresponding inclusion.
Both $F$ and $\overline{\operatorname{Cancel}}_m$ preserve the top skeletal pushout
\[
  X\simeq X_{\leq m-1}\mathop{\amalg}_{E\times\partial c_m}(E\times c_m)
\]
and its space-indexed coproducts.
For $F$ this follows from preservation of colimits by $F_0$ and $\iota$ (\lk{section*.70}{Lemma\nobreakspace 1.1.29\null \nobreakspace\textup{{\textup  {(i)}}\null }}).
For $\overline{\operatorname{Cancel}}_m$, use its expression in Step~1 as $\Luniv\circ\operatorname{Cancel}_m^{\Seg}\circ N_{\Theta_m}$ and \lk{section*.941}{Lemma\nobreakspace 8.6.4\null \nobreakspace\textup{{\textup  {(i)}}\null }}.
In the naturality diagram
\[
  \dg{121}{174.91pt}{44.82253pt}{44.82253pt}
\]
the top square is a pushout.
By Step~2, $\overline{j}$ is an equivalence at $\partial c_m,X_{\leq m-1}\in\Free_{m-1}$, so the outer rectangle identifies with the top skeletal pushout after applying $\overline{\operatorname{Cancel}}_m$.
Thus the bottom square is a pushout \cite[{Proposition~7.6.2.40, \href{https://kerodon.net/tag/03FZ}{Tag\nobreakspace 03FZ}}]{Lur18}.

For $m=1$, the map $\overline{j}_{c_1}$ attaches the edge opposite the chosen edge of $K_1$ and then attaches $\kappa_1$ (\lk{definition.8.6.1}{Definition\nobreakspace 8.6.1\null }, \lk{construction.8.6.6}{Construction\nobreakspace 8.6.6\null }).
For general $m$, the corresponding map of globes with their cancellation diagrams is the $(m-1)$-fold suspension of this map, since $(-)^{\opd{m}}$ shifts under suspension (\lk{section*.360}{Proposition\nobreakspace 4.2.2\null \nobreakspace\textup{{\textup  {(iv)}}\null }}).
By \lk{lemma.4.1.7}{Lemma\nobreakspace 4.1.7\null }, $\overline{j}_{c_m}$ factors as the dimension inclusion of an $m$-cell attachment and an $(m+1)$-cell attachment.
Tensoring their pushout squares by $E$ and pasting along $E\times F(c_m)\to F(X)$ expresses $\overline{j}_X$ as a composite of an $m$-cell attachment and an $(m+1)$-cell attachment in the respective dimensions (\lk{lemma.1.1.9}{Lemma\nobreakspace 1.1.9\null }, \lk{section*.70}{Lemma\nobreakspace 1.1.29\null \nobreakspace\textup{{\textup  {(i)}}\null }}).
Both attachments are inert (\lk{theorem.2.3.25}{Theorem\nobreakspace 2.3.25\null }).
Hence their composite in $\Catn{m+1}$ is inert (\lk{section*.94}{Lemma\nobreakspace 1.2.17\null \nobreakspace\textup{{\textup  {(ii)}}\null }}, \lk{section*.84}{Proposition\nobreakspace 1.2.15\null \nobreakspace\textup{{\textup  {(ii)}}\null }}).

\emph{Step~4: molecularity and~\lk{equation.8.3}{Equation\nobreakspace 8.3\null }~\lk{section*.952}{\textup{{\textup  {(ii)}}\null }}.}
Write $q_{c_m}\colon c_{m+1}\actto\overline{\operatorname{Cancel}}_m^{\Theta}(c_m)=\overline{\operatorname{Cancel}}_m(c_m)$ for the active mark of the $(m+1)$-atom $\overline{\operatorname{Cancel}}_m^{\Theta}(c_m)=\Sigma^{m-1}\Free(K_1)\simeq\At(c_m\circ_{m-1}c_m^{\opd{m}},1_{c_{m-1}})$ (\lk{definition.3.3.1}{Definition\nobreakspace 3.3.1\null }, \lk{lemma.4.1.5}{Lemma\nobreakspace 4.1.5\null }, \lk{proposition.4.1.11}{Proposition\nobreakspace 4.1.11\null }).
For every $m$-molecule $(W,p_W)\in\Mol_m$, put $q_W=\overline{\operatorname{Cancel}}_m(p_W)\circ q_{c_m}\colon c_{m+1}\to\overline{\operatorname{Cancel}}_m(W)$.
Inductive generation of $W\in\Mol_m$ (\lk{theorem.3.3.7}{Theorem\nobreakspace 3.3.7\null }) shows simultaneously that $q_W$ is active, so $(\overline{\operatorname{Cancel}}_m(W),q_W)\in\Mol_{m+1}$, and verifies~\lk{equation.8.3}{Equation\nobreakspace 8.3\null }:
\begin{enumerate}[label=\textup{(\alph*)}]
  \item
  \emph{Identity molecules $W=J_{m-1}^m U$ ($U\in\Mol_{m-1}$, $p_W=p_U\circ\walkingid$).}
  Since $\Gen_m(W)=\varnothing$, we have $\overline{\operatorname{Cancel}}_m(W)\simeq J_{m-1}^{m+1}U$ with $\overline{\operatorname{Cancel}}_m(p_U)=\iota(p_U)$ active (\lk{section*.97}{Lemma\nobreakspace 1.2.18\null \nobreakspace\textup{{\textup  {(i)}}\null }}).
  Because $\overline{\operatorname{Cancel}}_1^{\Theta}(\walkingid)$ sends $\kappa_1\mapsto 1_{1_0}=\walkingid^2$, $(m-1)$-fold suspension (\lk{lemma.4.1.5}{Lemma\nobreakspace 4.1.5\null }) gives $\overline{\operatorname{Cancel}}_m^{\Theta}(\walkingid)\circ q_{c_m}\simeq\walkingid^2$.
  Hence $q_W\simeq\iota(p_U)\circ\walkingid^2$ is the active mark of $J_{m-1}^{m+1}U$ (\lk{section*.91}{Corollary\nobreakspace 1.2.16\null \nobreakspace\textup{{\textup  {(ii)}}\null }}, \lk{section*.97}{Lemma\nobreakspace 1.2.18\null \nobreakspace\textup{{\textup  {(i)}}\null }}, \lk{section*.84}{Proposition\nobreakspace 1.2.15\null \nobreakspace\textup{{\textup  {(ii)}}\null }}).
  Moreover $\partial_m^\pm(J_{m-1}^{m+1}U)\simeq J_{m-1}^m U\simeq W\circ_{m-1}W^{\opd{m}}\simeq J_{m-1}^m(\partial_{m-1}^+W)$ (\lk{section*.309}{Lemma\nobreakspace 3.4.1\null \nobreakspace\textup{{\textup  {(i)}}\null }}, \lk{section*.62}{Proposition\nobreakspace 1.1.28\null \nobreakspace\textup{{\textup  {(iii)}}\null }}).
  \item
  \emph{Atoms $A=\At(\partial A)=\At(P_-,P_+)$ with common $(m-1)$-profile $B=\partial P_-\simeq\partial P_+$ (\lk{section*.276}{Theorem\nobreakspace 3.2.3\null \nobreakspace\textup{{\textup  {(ii)}}\null }}).}
  Here $A\simeq\partial A\amalg_{\partial c_m}c_m$ along the active attaching sphere $\beta\colon\partial c_m\actto\partial A=P_-\amalg_B P_+$, whose cobase change along $\partial c_m\inertto c_m$ is $p_A\colon c_m\actto A$ (\lk{definition.3.3.1}{Definition\nobreakspace 3.3.1\null }).
  By \lk{section*.941}{Lemma\nobreakspace 8.6.4\null \nobreakspace\textup{{\textup  {(i)}}\null }}, the atom attachment has nerve pushout
  \[
    N_{\Theta_m}(A)\;\simeq\;N_{\Theta_m}(\partial A)\mathop{\amalg}_{N_{\Theta_m}(\partial c_m)}^{\Seg(\Theta_m)}N_{\Theta_m}(c_m).
  \]
  Since $\overline{\operatorname{Cancel}}_m$ fixes $\partial c_m,\partial A\in\Free_{m-1}$, we obtain a pushout $\overline{\operatorname{Cancel}}_m(A)\simeq\partial A\amalg_{\partial c_m}\overline{\operatorname{Cancel}}_m^{\Theta}(c_m)$ in $\Catn{m+1}$.
  In this pushout, $\overline{\operatorname{Cancel}}_m(p_A)\colon\overline{\operatorname{Cancel}}_m^{\Theta}(c_m)\actto\overline{\operatorname{Cancel}}_m(A)$ is the cobase change of $\beta\in\Act$ and is therefore active (\lk{section*.90}{Corollary\nobreakspace 1.2.16\null \nobreakspace\textup{{\textup  {(i)}}\null }}).
  Thus $q_A=\overline{\operatorname{Cancel}}_m(p_A)\circ q_{c_m}$ is active (\lk{section*.84}{Proposition\nobreakspace 1.2.15\null \nobreakspace\textup{{\textup  {(ii)}}\null }}).

  We identify $(\overline{\operatorname{Cancel}}_m(A),q_A)$ with the atom $\At(Q,1_{P_+})$, where $Q=A\circ_{m-1}A^{\opd{m}}$.
  Write $D=\partial A$ and $T=P_+\amalg_B P_+$.
  Reversal exchanges the faces $P_-$ and $P_+$ of $A$ and fixes $B$ (\lk{section*.359}{Proposition\nobreakspace 4.2.2\null \nobreakspace\textup{{\textup  {(iii)}}\null }}, \lk{lemma.4.2.3}{Lemma\nobreakspace 4.2.3\null }).
  Hence $Q=A^{\opd{m}}\amalg_{P_-}A$, and its boundary $T$ consists of the two outer copies of $P_+$ (\lk{section*.277}{Theorem\nobreakspace 3.2.3\null \nobreakspace\textup{{\textup  {(iii)}}\null }}, \lk{section*.313}{Lemma\nobreakspace 3.4.1\null \nobreakspace\textup{{\textup  {(iii)}}\null }\nobreakspace\textup{{\textup  {(b)}}\null }}).
  The boundary map of $1_{P_+}$ is the codiagonal $T\to P_+$ (\lk{section*.309}{Lemma\nobreakspace 3.4.1\null \nobreakspace\textup{{\textup  {(i)}}\null }}, \lk{section*.276}{Theorem\nobreakspace 3.2.3\null \nobreakspace\textup{{\textup  {(ii)}}\null }}).
  For $m=1$ we have $B=\varnothing$ and $P_\pm\simeq c_0$ (\lk{lemma.3.1.18}{Lemma\nobreakspace 3.1.18\null }).
  If the $m$-cells of $A$ and $A^{\opd{m}}$ are omitted, the boundary $Q\amalg_T P_+$ of the atom becomes
  \[
    (D\mathop{\amalg}_{P_-}D)\mathop{\amalg}_T P_+
    \;\simeq\;(P_-\mathop{\amalg}_B T)\mathop{\amalg}_T P_+
    \;\simeq\;D,
  \]
  where both copies of $D$ map by the identity.
  Attaching the two cells again gives
  \[
    Q\mathop{\amalg}_T P_+
    \;\simeq\;A\mathop{\amalg}_{D}A^{\opd{m}}
    \;\simeq\;D\mathop{\amalg}_{\partial c_m}\partial\overline{\operatorname{Cancel}}_m^{\Theta}(c_m).
  \]
  This is the realization of the $m$-skeleton of $\overline{\operatorname{Cancel}}_m(\Gen(A))$, with $e$ attached along $\beta$ and $e^{\op}$ along $\beta$ with its hemispheres exchanged (\lk{definition.3.3.1}{Definition\nobreakspace 3.3.1\null }, \lk{section*.357}{Proposition\nobreakspace 4.2.2\null \nobreakspace\textup{{\textup  {(i)}}\null }}).

  The attaching sphere of $\At(Q,1_{P_+})$ is the image of the attaching sphere of $\overline{\operatorname{Cancel}}_m^{\Theta}(c_m)$ under the map induced by $\beta$ (\lk{section*.276}{Theorem\nobreakspace 3.2.3\null \nobreakspace\textup{{\textup  {(ii)}}\null }}, \lk{section*.277}{Theorem\nobreakspace 3.2.3\null \nobreakspace\textup{{\textup  {(iii)}}\null }}, \lk{section*.278}{Theorem\nobreakspace 3.2.3\null \nobreakspace\textup{{\textup  {(iv)}}\null }}).
  On the source hemisphere both are the mark of $Q$, which glues the marks of $A^{\opd{m}}$ and $A$ along the mark of $P_-$.
  On the target hemisphere both are the mark $p_{P_+}\circ\walkingid$ of $1_{P_+}$.
  On the common boundary both glue two copies of $p_{P_+}$ along the mark of $B$, and the codiagonal is natural for this map of pushouts.
  Attaching the remaining cell $\kappa_e$ along this sphere therefore gives $\overline{\operatorname{Cancel}}_m(A)$ with the mark $q_A$.
  By \lk{section*.310}{Lemma\nobreakspace 3.4.1\null \nobreakspace\textup{{\textup  {(ii)}}\null }} we obtain
  \[
    \partial_m^-\overline{\operatorname{Cancel}}_m(A)\simeq A\circ_{m-1}A^{\opd{m}},
    \qquad
    \partial_m^+\overline{\operatorname{Cancel}}_m(A)\simeq1_{P_+}=J_{m-1}^m(\partial_{m-1}^+A).
  \]
  \item
  \emph{Lower composites $W=W_2\circ_r W_1$ ($0\leq r<m-1$) along $R=\partial_r^+W_1\simeq\partial_r^-W_2\in\Mol_r$ (\lk{section*.277}{Theorem\nobreakspace 3.2.3\null \nobreakspace\textup{{\textup  {(iii)}}\null }}).}
  Here $p_W=(p_{W_1}\amalg_{p_R}p_{W_2})\circ\nabla_{r,m}$.
  At $r=0$ ($m\geq2$), $\overline{\operatorname{Cancel}}_m^{\Theta}(\nabla_{0,m})$ transposes under $\Sigma\dashv\Hom_{(-)}(-,+)$ to the diagonal on $\overline{\operatorname{Cancel}}_{m-1}^{\Theta}(c_{m-1})$, so $\overline{\operatorname{Cancel}}_m^{\Theta}(\nabla_{0,m})\circ q_{c_m}\simeq(q_{c_m}\amalg_{c_0}q_{c_m})\circ\nabla_{0,m+1}$.
  Suspending $r$ times (\lk{lemma.4.1.5}{Lemma\nobreakspace 4.1.5\null }) gives $\overline{\operatorname{Cancel}}_m^{\Theta}(\nabla_{r,m})\circ q_{c_m}\simeq(q_{c_m}\amalg_{c_r}q_{c_m})\circ\nabla_{r,m+1}$.
  Since $\overline{\operatorname{Cancel}}_m$ preserves inert pushouts and fixes $R\in\Free_{m-1}$, we obtain $\overline{\operatorname{Cancel}}_m(W)\simeq\overline{\operatorname{Cancel}}_m(W_1)\amalg_R\overline{\operatorname{Cancel}}_m(W_2)$ with $q_W\simeq(q_{W_1}\amalg_{p_R}q_{W_2})\circ\nabla_{r,m+1}$.
  By induction, $q_W$ is the active mark of $\overline{\operatorname{Cancel}}_m(W_2)\circ_r\overline{\operatorname{Cancel}}_m(W_1)$ (\lk{section*.277}{Theorem\nobreakspace 3.2.3\null \nobreakspace\textup{{\textup  {(iii)}}\null }}).
  By induction and \lk{section*.312}{Lemma\nobreakspace 3.4.1\null \nobreakspace\textup{{\textup  {(iii)}}\null }\nobreakspace\textup{{\textup  {(a)}}\null }}, its target $m$-face is the composite $J_{m-1}^m(\partial_{m-1}^+W_2)\circ_r J_{m-1}^m(\partial_{m-1}^+W_1)\simeq J_{m-1}^m(\partial_{m-1}^+W)$ (\lk{section*.67}{Proposition\nobreakspace 1.1.28\null \nobreakspace\textup{{\textup  {(iii)}}\null }\nobreakspace\textup{{\textup  {(e)}}\null }}), and its source $m$-face is
  \[
    (W_2\circ_{m-1}W_2^{\opd{m}})\circ_r(W_1\circ_{m-1}W_1^{\opd{m}}).
  \]
  We compare this face with $W\circ_{m-1}W^{\opd{m}}$, where $W^{\opd{m}}\simeq W_2^{\opd{m}}\circ_r W_1^{\opd{m}}$ (\lk{section*.359}{Proposition\nobreakspace 4.2.2\null \nobreakspace\textup{{\textup  {(iii)}}\null }}).
  Both glue the same four molecules, and the two underlying categories are the same colimit formed in two orders.
  For the marks, put $u=\Sigma^{m-r-2}[2]$.
  Then $\Sigma^r([2];u,u)\simeq(c_m\amalg_{c_{m-1}}c_m)\amalg_{c_r}(c_m\amalg_{c_{m-1}}c_m)$ by the binary partitions of \lk{definition.5.3.1}{Definition\nobreakspace 5.3.1\null } (\lk{proposition.A.3.17}{Proposition\nobreakspace A.3.17\null }).
  The two total composites $c_m\to\Sigma^r([2];u,u)$ agree by the interchange law in this gaunt category.
  Composing them with the functor induced by the four marks identifies the marks of the two faces.
  \item
  \emph{Top composites $W=W_2\circ_{m-1}W_1$ along $M=\partial_{m-1}^+W_1\simeq\partial_{m-1}^-W_2\in\Mol_{m-1}$ (\lk{section*.277}{Theorem\nobreakspace 3.2.3\null \nobreakspace\textup{{\textup  {(iii)}}\null }}).}
  Here $p_W=(p_{W_1}\amalg_{p_M}p_{W_2})\circ\nabla_{m-1,m}$ with $\nabla_{m-1,m}=\Sigma^{m-1}(d^1)$ (\lk{lemma.4.1.5}{Lemma\nobreakspace 4.1.5\null }).
  By the nested formula for $\overline{\operatorname{Cancel}}_1^{\Theta}(d^1)$ and $(m-1)$-fold suspension (\lk{lemma.4.1.5}{Lemma\nobreakspace 4.1.5\null }, \lk{proposition.4.1.11}{Proposition\nobreakspace 4.1.11\null }), $\overline{\operatorname{Cancel}}_m^{\Theta}(\nabla_{m-1,m})\circ q_{c_m}$ equals $q_{c_m}^{(2)}\circ_m(1_{c_m^{(2)}}\circ_{m-1}q_{c_m}^{(1)}\circ_{m-1}1_{(c_m^{(2)})^{\opd{m}}})$ in the gaunt category $\overline{\operatorname{Cancel}}_m^{\Theta}(\Sigma^{m-1}[2])\simeq\overline{\operatorname{Cancel}}_m^{\Theta}(c_m)\amalg_{c_{m-1}}\overline{\operatorname{Cancel}}_m^{\Theta}(c_m)$.
  Applying $\overline{\operatorname{Cancel}}_m(p_{W_1}\amalg_{p_M}p_{W_2})$ and using naturality of $\overline{j}_+,\overline{j}_-$ on $\Free_m$ together with inert-pushout preservation and the pushout cancellation
  \begin{equations*}[rL]
    &\bigl(W_2^{\opd{m}}\mathop{\amalg}_M\overline{\operatorname{Cancel}}_m(W_1)\mathop{\amalg}_M W_2\bigr)\mathop{\amalg}_{W_2^{\opd{m}}\amalg_M W_2}\overline{\operatorname{Cancel}}_m(W_2)\\
    &\qquad\simeq\overline{\operatorname{Cancel}}_m(W_1)\mathop{\amalg}_M\overline{\operatorname{Cancel}}_m(W_2)
    \;\simeq\;\overline{\operatorname{Cancel}}_m(W)
  \end{equations*}
  identifies $(\overline{\operatorname{Cancel}}_m(W),q_W)$ with $\overline{\operatorname{Cancel}}_m(W_2)\circ_m(1_{W_2}\circ_{m-1}\overline{\operatorname{Cancel}}_m(W_1)\circ_{m-1}1_{W_2^{\opd{m}}})$.
  Its mark $q_W$ is therefore active by induction and \lk{section*.277}{Theorem\nobreakspace 3.2.3\null \nobreakspace\textup{{\textup  {(iii)}}\null }}, with $m$-faces $\partial_m^-\simeq W\circ_{m-1}W^{\opd{m}}$ and $\partial_m^+\simeq J_{m-1}^m(\partial_{m-1}^+W)$ (\lk{section*.311}{Lemma\nobreakspace 3.4.1\null \nobreakspace\textup{{\textup  {(iii)}}\null }}, \lk{section*.359}{Proposition\nobreakspace 4.2.2\null \nobreakspace\textup{{\textup  {(iii)}}\null }}).
\end{enumerate}

\emph{Step~5: $\overline{\operatorname{Cancel}}_m$ preserves active morphisms in $\Free_m$ and is extendable.}
First, let $(W,p_W)\in\Mol_m$ and let $f\colon W\actto W'$ be active in $\Free_m$.
The composite $p'_{W'}=f\circ p_W\colon c_m\actto W'$ is active (\lk{section*.84}{Proposition\nobreakspace 1.2.15\null \nobreakspace\textup{{\textup  {(ii)}}\null }}), so $(W',p'_{W'})\in\Mol_m$.
Hence both $q_W$ and $\overline{\operatorname{Cancel}}_m(f)\circ q_W\simeq\overline{\operatorname{Cancel}}_m(f\circ p_W)\circ q_{c_m}=q_{(W',p'_{W'})}$ are active by Step~4, applied to $(W,p_W)$ and to $(W',p'_{W'})$.
Left cancellation (\lk{section*.86}{Proposition\nobreakspace 1.2.15\null \nobreakspace\textup{{\textup  {(iv)}}\null }}) makes $\overline{\operatorname{Cancel}}_m(f)$ active.
Second, let $f\colon X\actto Y$ be an arbitrary active morphism in $\Free_m$.
By \lk{theorem.3.3.12}{Theorem\nobreakspace 3.3.12\null } and \lk{theorem.2.6.2}{Theorem\nobreakspace 2.6.2\null }, $X\simeq\colim_{A\in(\Atom_m)_{/\Gen(X)}}A$ as a computad colimit.
Taking the functorial active--inert factorization $A\xactto[a_A]\Supp(f|_A)\xinertto Y$ of each restriction $f|_A$ (\lk{lemma.1.3.3}{Lemma\nobreakspace 1.3.3\null }, \lk{corollary.2.6.8}{Corollary\nobreakspace 2.6.8\null }), \lk{lemma.3.1.12}{Lemma\nobreakspace 3.1.12\null } identifies $Y\simeq\Supp(f)\simeq\colim_{A\in(\Atom_m)_{/\Gen(X)}}\Supp(f|_A)$ as a computad colimit in $\Free_m$ with $f\simeq\colim_A a_A$ in $\Fun([1],\Catn{m})$.
Since $\overline{\operatorname{Cancel}}_m$ preserves computad colimits (\lk{theorem.2.6.2}{Theorem\nobreakspace 2.6.2\null }, \lk{lemma.2.1.7}{Lemma\nobreakspace 2.1.7\null }), we obtain $\overline{\operatorname{Cancel}}_m(f)\simeq\colim_A\overline{\operatorname{Cancel}}_m(a_A)$ in $\Fun([1],\Catn{m+1})$.
Every $k$-atom $A\in\Atom_m$ ($0\leq k\leq m$) underlies the $m$-molecule $J_k^m A\in\Mol_m$ (\lk{section*.278}{Theorem\nobreakspace 3.2.3\null \nobreakspace\textup{{\textup  {(iv)}}\null }}), so each $\overline{\operatorname{Cancel}}_m(a_A)$ is active by the molecular case, and therefore $\overline{\operatorname{Cancel}}_m(f)$ is active (\lk{section*.90}{Corollary\nobreakspace 1.2.16\null \nobreakspace\textup{{\textup  {(i)}}\null }}).
Finally, because $\overline{\operatorname{Cancel}}_m$ preserves inert pushouts, active maps, inert maps, and $m$-atoms, and fixes $(-)_{\leq m-1}$, frames map to active maps computadic through dimension $m-1=\max(0,(m+1)-2)$, making $\overline{\operatorname{Cancel}}_m$ extendable (\lk{definition.8.2.10}{Definition\nobreakspace 8.2.10\null }).
\end{proof}

\begin{definition}[Underlying cancellation functors]
\label{def:actnec-underlying-cancel}
For every $m\geq1$, the functor and objectwise-inert natural transformations of \lk{proposition.8.6.8}{Proposition\nobreakspace 8.6.8\null } are denoted $\overline{\operatorname{Cancel}}_m\colon\Free_m\to\Free_{m+1}$, $\overline{j}_+\colon\iota\Rightarrow\overline{\operatorname{Cancel}}_m$, and $\overline{j}_-\colon\iota((-)^{\opd{m}})\Rightarrow\overline{\operatorname{Cancel}}_m$.
\end{definition}

\begin{construction}[Cancellation on occurrence categories]
\label{con:actnec-cancel}
For every $m\geq1$, applying \lk{corollary.8.2.12}{Corollary\nobreakspace 8.2.12\null } to the extendable functor $\overline{\operatorname{Cancel}}_m\colon\Free_m\to\Free_{m+1}$ (\lk{section*.951}{Proposition\nobreakspace 8.6.8\null \nobreakspace\textup{{\textup  {(i)}}\null }}, \lk{definition.8.6.9}{Definition\nobreakspace 8.6.9\null }) defines the \emph{cancellation functor}
\[
  \operatorname{Cancel}_m=(\overline{\operatorname{Cancel}}_m)^+\colon\Mol_m^+\longrightarrow\Mol_{m+1}^+,
\]
preserving active and inert morphisms, extending $\overline{\operatorname{Cancel}}_m|_{\Mol_m}$, and satisfying $\rho_{m+1}\circ\operatorname{Cancel}_m\simeq\overline{\operatorname{Cancel}}_m\circ\rho_m$.
\end{construction}

\begin{corollary}[The cancellation inclusions lift to $\Mol_{m+1}^+$]
\label{cor:actnec-cancel-inert-data}
Let $m\geq1$, let $\operatorname{Cancel}_m\colon\Mol_m^+\to\Mol_{m+1}^+$ be as in \lk{construction.8.6.10}{Construction\nobreakspace 8.6.10\null }, and let $\theta_{\mathrm{dual}}\colon(-)^{\opd{m}}\circ J_{m-1}^m\xrightarrow{\simeq}J_{m-1}^m$ be the duality equivalence of \lk{section*.934}{Lemma\nobreakspace 8.5.8\null \nobreakspace\textup{{\textup  {(iv)}}\null }}.
Put $F_+=J_m^{m+1}$ and $F_-=J_m^{m+1}\circ(-)^{\opd{m}}$, and consider the objectwise-inert transformations
\[
  \overline{j}_+\circ\rho_m\colon\iota\rho_m\Longrightarrow\rho_{m+1}\operatorname{Cancel}_m,
  \qquad
  \overline{j}_-\circ\rho_m\colon\iota\bigl((-)^{\opd{m}}\rho_m\bigr)\Longrightarrow\rho_{m+1}\operatorname{Cancel}_m
\]
of \lk{section*.953}{Proposition\nobreakspace 8.6.8\null \nobreakspace\textup{{\textup  {(iii)}}\null }}.
Then the fibres over $\overline{j}_\pm\circ\rho_m$ of postcomposition with $\rho_{m+1}$ on the mapping spaces $\Map_{\Fun(\Mol_m^+,\Mol_{m+1}^+)}(F_\pm,\operatorname{Cancel}_m)$ are contractible.
Their points, unique up to contractible choice, are inert natural transformations
\[
  j_+\colon J_m^{m+1}\Longrightarrow\operatorname{Cancel}_m,
  \qquad
  j_-\colon J_m^{m+1}\circ(-)^{\opd{m}}\Longrightarrow\operatorname{Cancel}_m.
\]
Moreover, the restrictions $j_+|_{J_{m-1}^m}$ and $j_-|_{J_{m-1}^m}$ are natural equivalences, and the underlying identification of \lk{section*.953}{Proposition\nobreakspace 8.6.8\null \nobreakspace\textup{{\textup  {(iii)}}\null }} lifts uniquely up to contractible choice to a homotopy in $\Fun(\Mol_{m-1}^+,\Mol_{m+1}^+)$:
\[
  j_+\big|_{J_{m-1}^m}\;\simeq\;j_-\big|_{J_{m-1}^m}\circ J_m^{m+1}\bigl(\theta_{\mathrm{dual}}^{-1}\bigr).
\]
\end{corollary}
\begin{proof}[prf:actnec-cancel-inert-data]
The functors $J_m^{m+1}$, $J_m^{m+1}\circ(-)^{\opd{m}}$, and $J_{m-1}^{m+1}$ preserve active and inert morphisms (\lk{proposition.8.2.36}{Proposition\nobreakspace 8.2.36\null }, \lk{definition.8.2.38}{Definition\nobreakspace 8.2.38\null }, \lk{section*.932}{Lemma\nobreakspace 8.5.8\null \nobreakspace\textup{{\textup  {(ii)}}\null }}).
For every $m$-atom $A\in\Mol_m$, its reversal $A^{\opd{m}}$ is an $m$-atom (\lk{section*.359}{Proposition\nobreakspace 4.2.2\null \nobreakspace\textup{{\textup  {(iii)}}\null }}, \lk{lemma.8.5.8}{Lemma\nobreakspace 8.5.8\null }), so both $J_m^{m+1}(A)$ and $J_m^{m+1}(A^{\opd{m}})$ are identity-extended $m$-atoms in the essential image of $\Atom_{m+1}\hookrightarrow(\Mol_{m+1}^+)^{\Inert}$ (\lk{proposition.8.2.36}{Proposition\nobreakspace 8.2.36\null }, \lk{proposition.7.2.38}{Proposition\nobreakspace 7.2.38\null }).
For every $(m-1)$-atom $B\in\Mol_{m-1}$, $J_{m-1}^{m+1}(B)$ is an identity-extended $(m-1)$-atom in the essential image of $\Atom_{m+1}\hookrightarrow(\Mol_{m+1}^+)^{\Inert}$.

Applying \lk{theorem.8.5.5}{Theorem\nobreakspace 8.5.5\null } at $p=1$, $(a_1,n)=(m,m+1)$ to the triples $(J_m^{m+1},\operatorname{Cancel}_m,\overline{j}_+\circ\rho_m)$ and $(J_m^{m+1}\circ(-)^{\opd{m}},\operatorname{Cancel}_m,\overline{j}_-\circ\rho_m)$ shows that the realization fibres are contractible, and their lifts $j_+$ and $j_-$ are objectwise inert by \lk{lemma.8.1.9}{Lemma\nobreakspace 8.1.9\null }.
The transformations $j_+|_{J_{m-1}^m}$ and $j_-|_{J_{m-1}^m}\circ J_m^{m+1}(\theta_{\mathrm{dual}}^{-1})$ both run from $J_{m-1}^{m+1}$ to $\operatorname{Cancel}_m\circ J_{m-1}^m$.
Under $\rho_m\circ J_{m-1}^m\simeq\iota\circ\rho_{m-1}$ (\lk{proposition.8.2.36}{Proposition\nobreakspace 8.2.36\null }), $\theta_{\mathrm{dual}}$ realizes $\delta\circ\rho_{m-1}$ (\lk{section*.934}{Lemma\nobreakspace 8.5.8\null \nobreakspace\textup{{\textup  {(iv)}}\null }}).
Hence the realizations of the two transformations are identified by the equivalence
\[
  \overline{j}_+\big|_{\Free_{m-1}}\circ\rho_{m-1}
  \;\simeq\;
  \bigl(\overline{j}_-\big|_{\Free_{m-1}}\circ\iota(\delta^{-1})\bigr)\circ\rho_{m-1}
\]
of \lk{section*.953}{Proposition\nobreakspace 8.6.8\null \nobreakspace\textup{{\textup  {(iii)}}\null }}, whose two sides are natural equivalences.
Thus both restrictions are objectwise active and inert (\lk{lemma.8.1.9}{Lemma\nobreakspace 8.1.9\null }, \lk{section*.84}{Proposition\nobreakspace 1.2.15\null \nobreakspace\textup{{\textup  {(ii)}}\null }}), and therefore natural equivalences (\lk{proposition.1.2.4}{Proposition\nobreakspace 1.2.4\null }, \lk{theorem.7.1.41}{Theorem\nobreakspace 7.1.41\null }).
Applying \lk{theorem.8.5.5}{Theorem\nobreakspace 8.5.5\null } at $p=1$, $(a_1,n)=(m-1,m+1)$ (including $m=1$, where $a_1=0$) shows that the fibre over $\overline{j}_+|_{\Free_{m-1}}\circ\rho_{m-1}$ is contractible, yielding the asserted homotopy uniquely up to contractible choice among lifts of that underlying identification.
\end{proof}

\begin{definition}[Functorial cancellation operators]
\label{def:actnec-functorial-cancel}
For every $m\geq1$, the functor of \lk{construction.8.6.10}{Construction\nobreakspace 8.6.10\null } and its lifted inert inclusions of \lk{corollary.8.6.11}{Corollary\nobreakspace 8.6.11\null } are denoted $\operatorname{Cancel}_m\colon\Mol_m^+\to\Mol_{m+1}^+$, $j_+\colon J_m^{m+1}\Rightarrow\operatorname{Cancel}_m$, and $j_-\colon J_m^{m+1}\circ(-)^{\opd{m}}\Rightarrow\operatorname{Cancel}_m$.
\end{definition}

\subsection{Realized presentations}

\begin{definition}[Realized presentations]
\label{def:amb-realized-presentations}
Let $n\geq0$ and write $\cC=\Mol_n^+$ (\lk{theorem.7.1.41}{Theorem\nobreakspace 7.1.41\null }, \lk{convention.7.1.47}{Convention\nobreakspace 7.1.47\null }) with realization functor $\rho_n\colon\cC\to\Free_n\hookrightarrow\Catn{n}$ (\lk{construction.7.1.44}{Construction\nobreakspace 7.1.44\null }, \lk{convention.7.1.47}{Convention\nobreakspace 7.1.47\null }).
For every $B\in\Free_n$, define the presheaf $G_B\in\PSh(\cC)$ by
\[
  G_B=\rho_n^*\Map_{\Catn{n}}(-,B),
  \qquad
  G_B(A)=\Map_{\Catn{n}}(\rho_n A,B)
  \quad(A\in\cC).
\]
Form the pullback along $B\mapsto G_B$ and $\ev_1$,
\[
  \mathsf{Aug}_{\mathrm{real}}(\cC)
  =\Free_n\mathop{\times}_{\PSh(\cC)}\operatorname{Ar}\bigl(\PSh(\cC)\bigr),
\]
with target projection $\pi_{\mathrm{real}}\colon\mathsf{Aug}_{\mathrm{real}}(\cC)\to\Free_n$.
An object $(B,W,\nu)$ of $\mathsf{Aug}_{\mathrm{real}}(\cC)$ is an augmentation $\nu\colon W\to G_B$ in $\PSh(\cC)$.
\begin{enumerate}[label=\textup{(\arabic*)}]
  \item\ilb{item:amb-realized-presentations-ac}
  An augmentation $\nu\colon W\to G_B$ is \emph{active-cartesian} if, for every active morphism $a\colon A\actto A'$ in $\cC$, the naturality square
  \[
    \dg{122}{113.23242pt}{29.86682pt}{32.45749pt}
  \]
  is cartesian in $\Spa$.
  Write $\mathsf{Aug}_{\mathrm{real}}^{\mathrm{ac}}(\cC)\hookrightarrow\mathsf{Aug}_{\mathrm{real}}(\cC)$ for the full subcategory of active-cartesian augmentations.
  \item\ilb{item:amb-realized-presentations-realized}
  An augmentation $\nu\colon W\to G_B$ is a \emph{realized presentation} if it is active-cartesian and, for every atom $A\in\Atom_n$ (\lk{convention.7.2.37}{Convention\nobreakspace 7.2.37\null }) and every inert functor $j\colon\rho_n A\inertto B$ in $\Catn{n}$, the fibre $\fib_j(\nu_A\colon W(A)\to G_B(A))$ is contractible.
  Write $\cG_{n,\mathrm{real}}\hookrightarrow\mathsf{Aug}_{\mathrm{real}}^{\mathrm{ac}}(\cC)$ for the full subcategory of realized presentations.
  \item\ilb{item:amb-realized-presentations-labels}
  For $F\in\PSh(\cC)$, a \emph{label} of $(B,W,\nu)\in\mathsf{Aug}_{\mathrm{real}}(\cC)$ in $F$ is a morphism $\lambda\colon W\to F$ in $\PSh(\cC)$.
\end{enumerate}
\end{definition}

Because $\Mol_n^+$ is essentially small (\lk{corollary.3.1.17}{Corollary\nobreakspace 3.1.17\null }, \lk{theorem.7.1.41}{Theorem\nobreakspace 7.1.41\null }, \lk{lemma.8.2.4}{Lemma\nobreakspace 8.2.4\null }, \lk{convention.7.1.47}{Convention\nobreakspace 7.1.47\null }), every presheaf $W\in\PSh(\Mol_n^+)$ is a small colimit of representables (\cite[{Theorem~8.4.2.1, \href{https://kerodon.net/tag/03W2}{Tag\nobreakspace 03W2}}]{Lur18}, \cite[{Definition~8.4.1.15, \href{https://kerodon.net/tag/03VP}{Tag\nobreakspace 03VP}}]{Lur18}).
The natural map $\yo(-)\Rightarrow G_{\rho_n(-)}$ sending $A\to P$ to $\rho_n(A\to P)\in\Map_{\Catn{n}}(\rho_n A,\rho_n P)$ compares \lk{definition.8.3.16}{Definition\nobreakspace 8.3.16\null } with \lk{definition.8.6.13}{Definition\nobreakspace 8.6.13\null }.

\needspace{6\baselineskip}
\begin{lemma}[Relative active-cartesian reflector and computad criterion]
\label{lem:amb-relative-reflector}
Let $n\geq0$ and write $\cC=\Mol_n^+$, with \lk{definition.8.6.13}{Definition\nobreakspace 8.6.13\null }.
\begin{enumerate}[label=\textup{(\roman*)}]
  \item\ilb{item:amb-relative-reflector-adjoint}
  The full inclusion $\mathsf{Aug}_{\mathrm{real}}^{\mathrm{ac}}(\cC)\hookrightarrow\mathsf{Aug}_{\mathrm{real}}(\cC)$ admits a left adjoint $\sR$ commuting with $\pi_{\mathrm{real}}\colon\mathsf{Aug}_{\mathrm{real}}(\cC)\to\Free_n$.
  For every $B\in\Free_n$, the fibre reflector $\sR_B\colon\PSh(\cC)_{/G_B}\to\PSh(\cC)_{/G_B}^{\mathrm{ac}}$ preserves all small colimits.
  Moreover, for every inert functor $j\colon E\inertto U$ in $\Free_n$, postcomposition with $G_j\colon G_E\to G_U$ preserves active-cartesian augmentations and satisfies
  \[
    \sR_U\bigl(X\to G_E\xrightarrow{\ G_j\ }G_U\bigr)
    \;\simeq\;
    \bigl(\sR_E(X)\to G_E\xrightarrow{\ G_j\ }G_U\bigr)
  \]
  naturally in $(X\to G_E)\in\PSh(\cC)_{/G_E}$.
  \item\ilb{item:amb-relative-reflector-criterion}
  Let $B\in\Free_n$.
  Every active-cartesian augmentation $\nu\colon W\to G_B$ admits a canonical presentation $W\simeq\colim_{z\in I}\yo A_z$ in $\PSh(\cC)_{/G_B}$ indexed by a small $\infty$-category $I$ of realized inert augmentations $u_z\colon\rho_n A_z\inertto B$, whose transition morphisms in $\cC$ are inert.
  Conversely, for every small diagram $I\to\cC\times_{\Catn{n}}(\Catn{n})_{/B}$ whose objects are realized inert augmentations $u_z\colon\rho_n A_z\inertto B$, the colimit $\colim_{z\in I}\yo A_z\to G_B$ is active-cartesian, and it is a realized presentation if and only if the induced computad morphism
  \[
    \colim_{z\in I}\Gen(A_z)\longrightarrow\Gen(B)
  \]
  is an equivalence in $\Cpd_n$.
\end{enumerate}
\end{lemma}
\begin{proof}[prf:amb-relative-reflector]
For $n=0$, we have $\cC=\Mol_0^+\simeq\{\bullet\}$ (\lk{convention.7.1.47}{Convention\nobreakspace 7.1.47\null }) and $\Free_0=\Catn{0}=\Spa$, and every morphism in $\Spa$ is inert (\lk{section*.95}{Lemma\nobreakspace 1.2.17\null \nobreakspace\textup{{\textup  {(iii)}}\null }}).
Every augmentation $W\to G_B=\const_B$ is active-cartesian, so $\sR=\id$, every $W\in\Spa_{/B}$ is the colimit over $W$ of copies of $\yo(\bullet)=\ast$ over $B$, and a map $\colim_{z\in I}\ast\to B$ has contractible fibres over all $j\in B$ if and only if it is an equivalence in $\Spa=\Cpd_0$.
Assertions~\lk{section*.959}{\textup{{\textup  {(i)}}\null }} and~\lk{section*.960}{\textup{{\textup  {(ii)}}\null }} follow for $n=0$ from this identification.
Assume henceforth that $n\geq1$.

\emph{Assertion~\lk{section*.959}{\textup{{\textup  {(i)}}\null }}.}
Fix $B\in\Free_n$ and let $\cH_B=\cC\times_{\Catn{n}}(\Catn{n})_{/B}$ be the category of elements of $G_B$, so that $\cH_B\to\cC$ is the right fibration classified by $G_B$.
Because $\cC$ is essentially small (\lk{corollary.3.1.17}{Corollary\nobreakspace 3.1.17\null }, \lk{theorem.7.1.41}{Theorem\nobreakspace 7.1.41\null }, \lk{lemma.8.2.4}{Lemma\nobreakspace 8.2.4\null }) and $\Catn{n}$ is locally small, $\cH_B$ is essentially small.
Write $\iota_B\colon\cH_B^{\mathrm{in}}\hookrightarrow\cH_B$ for the full subcategory spanned by pairs $(A,u\colon\rho_n A\to B)$ with $u$ inert.
Given $(A,u)\in\cH_B$, factor $u$ in $\Catn{n}$ as $\rho_n A\xactto[a]D\xinertto[j]B$ (\lk{lemma.1.3.3}{Lemma\nobreakspace 1.3.3\null }).
Since $B\in\Free_n$, the inert factor $D$ lies in $\Free_n$ (\lk{corollary.2.6.8}{Corollary\nobreakspace 2.6.8\null }).
By \lk{lemma.8.1.7}{Lemma\nobreakspace 8.1.7\null }, $a\colon\rho_n A\actto D$ lifts uniquely up to contractible choice to an active morphism $\tilde a\colon A\actto A'$ in $\cC$ with $\rho_n A'\simeq D$.
This yields an object $r_B(A,u)=(A',j)\in\cH_B^{\mathrm{in}}$ and an active morphism $\eta_{(A,u)}\colon(A,u)\to\iota_B(A',j)$ in $\cH_B$.
For every $(E,v)\in\cH_B^{\mathrm{in}}$, orthogonality $a\perp v$ (\lk{proposition.1.2.4}{Proposition\nobreakspace 1.2.4\null }) gives an equivalence $\Map_{(\Catn{n})_{/B}}(j,v)\xrightarrow{\simeq}\Map_{(\Catn{n})_{/B}}(u,v)$.
Combining this with the cartesian square of \lk{lemma.8.1.6}{Lemma\nobreakspace 8.1.6\null } and pullback pasting \cite[{Proposition~7.6.2.40, \href{https://kerodon.net/tag/03FZ}{Tag\nobreakspace 03FZ}}]{Lur18} yields the equivalences
\begin{equations*}[rL]
  \Map_{\cH_B}\bigl((A',j),(E,v)\bigr)
  &\simeq\Map_{\cC}(A',E)\mathop{\times}_{\Map(\rho_n A',\rho_n E)}\Map_{(\Catn{n})_{/B}}(j,v)\\
  &\xrightarrow{\ \simeq\ }\Map_{\cC}(A,E)\mathop{\times}_{\Map(\rho_n A,\rho_n E)}\Map_{(\Catn{n})_{/B}}(u,v)\\
  &\simeq\Map_{\cH_B}\bigl((A,u),(E,v)\bigr).
\end{equations*}
Hence $\iota_B$ admits a left adjoint $r_B\colon\cH_B\to\cH_B^{\mathrm{in}}$ with objectwise-active unit $\eta$ \cite[{Proposition~6.2.2.19, \href{https://kerodon.net/tag/02FA}{Tag\nobreakspace 02FA}}]{Lur18}.

Under the right-fibration slice equivalence $\PSh(\cC)_{/G_B}\simeq\PSh(\cH_B)$ \cite[{Corollary~9.8}]{HGN17}, an augmentation $\nu\colon W\to G_B$ is active-cartesian if and only if its corresponding presheaf $\widetilde W\in\PSh(\cH_B)$ sends every morphism $f\colon(A,u)\to(A',u')$ whose underlying arrow in $\cC$ is active to an equivalence in $\Spa$.
Because every unit $\eta_{(A,u)}$ is active, every active-cartesian $\widetilde W$ inverts all units $\eta_{(A,u)}$.
Conversely, suppose $\widetilde W$ inverts all units, and let $f\colon(A,u)\to(A',u')$ be active in $\cC$.
Then $\rho_n(r_B(f))$ is active by left cancellation in $\Catn{n}$ (\lk{section*.86}{Proposition\nobreakspace 1.2.15\null \nobreakspace\textup{{\textup  {(iv)}}\null }}) and inert by right cancellation in $\Catn{n}$, so $r_B(f)$ is both active and inert in $\cC$ (\lk{lemma.8.1.9}{Lemma\nobreakspace 8.1.9\null }) and hence an equivalence; two-out-of-three on the naturality square of $\eta$ shows that $\widetilde W(f)$ is an equivalence.
Thus $\PSh(\cC)_{/G_B}^{\mathrm{ac}}$ corresponds to the essential image of $r_B^*\colon\PSh(\cH_B^{\mathrm{in}})\to\PSh(\cH_B)$.
Since $r_B\dashv\iota_B$ gives $\iota_B^{\op}\dashv r_B^{\op}$, for every $e\in\cH_B^{\mathrm{in}}$ and $x\in\cH_B$ we have the equivalences
\[
  \bigl(r_B^*\yo_{\cH_B^{\mathrm{in}}}(e)\bigr)(x)
  =\Map_{\cH_B^{\mathrm{in}}}(r_B x,e)
  \simeq\Map_{\cH_B}(x,\iota_B e)
  =\bigl((\iota_B)_!\yo_{\cH_B^{\mathrm{in}}}(e)\bigr)(x).
\]
By colimit preservation and Yoneda (\lk{proposition.A.1.4}{Proposition\nobreakspace A.1.4\null }), $r_B^*\simeq(\iota_B)_!$.
Because $\iota_B$ is fully faithful, $r_B^*\simeq(\iota_B)_!$ is fully faithful, preserves all small colimits, and admits the left adjoint $(r_B)_!$, so the reflector $\sR_B=r_B^*(r_B)_!$ preserves all small colimits.

For an arbitrary functor $g\colon B\to B'$ in $\Free_n$, pulling back along $G_g\colon G_B\to G_{B'}$ preserves active-cartesian augmentations by pullback pasting in $\Spa$.
Therefore, for every $(B,W)\in\mathsf{Aug}_{\mathrm{real}}(\cC)$ and $(B',V)\in\mathsf{Aug}_{\mathrm{real}}^{\mathrm{ac}}(\cC)$, the fibre of the unit map
\[
  \Map_{\mathsf{Aug}_{\mathrm{real}}(\cC)}\bigl((B,\sR_B W),(B',V)\bigr)
  \longrightarrow
  \Map_{\mathsf{Aug}_{\mathrm{real}}(\cC)}\bigl((B,W),(B',V)\bigr)
\]
over each $g\in\Map_{\Free_n}(B,B')$ identifies with the equivalence
\[
  \Map_{\PSh(\cC)_{/G_B}}\bigl(\sR_B W,\,V\times_{G_{B'}}G_B\bigr)
  \xrightarrow{\ \simeq\ }
  \Map_{\PSh(\cC)_{/G_B}}\bigl(W,\,V\times_{G_{B'}}G_B\bigr).
\]
Hence the fibrewise reflectors assemble into a global left adjoint $\sR$ over $\Free_n$ \cite[{Proposition~6.2.2.19, \href{https://kerodon.net/tag/02FA}{Tag\nobreakspace 02FA}}]{Lur18}.
Finally, let $j\colon E\inertto U$ be inert in $\Free_n$.
For every active $a\colon A\actto A'$ in $\cC$, orthogonality $\rho_n a\perp j$ makes the square comparing $G_E$ and $G_U$ along $a^*$ cartesian; pullback pasting shows that postcomposition with $G_j$ preserves active-cartesian augmentations.
The universal property of $\sR$ over $j$ then yields the natural equivalence
\[
  \sR_U\bigl(X\to G_E\xrightarrow{\ G_j\ }G_U\bigr)
  \;\simeq\;
  \bigl(\sR_E(X)\to G_E\xrightarrow{\ G_j\ }G_U\bigr).
\]

\emph{Assertion~\lk{section*.960}{\textup{{\textup  {(ii)}}\null }}.}
By~\lk{section*.959}{\textup{{\textup  {(i)}}\null }}, every active-cartesian $\nu\colon W\to G_B$ lies in the essential image of $(\iota_B)_!\colon\PSh(\cH_B^{\mathrm{in}})\hookrightarrow\PSh(\cH_B)$.
Put $V=\iota_B^*\widetilde W$, and let $I$ be a small model of the category of elements $(\cH_B^{\mathrm{in}})_{/V}$.
Because $\cH_B^{\mathrm{in}}$ is essentially small, Yoneda density (\cite[{Theorem~8.4.2.1, \href{https://kerodon.net/tag/03W2}{Tag\nobreakspace 03W2}}]{Lur18}, \cite[{Definition~8.4.1.15, \href{https://kerodon.net/tag/03VP}{Tag\nobreakspace 03VP}}]{Lur18}) gives the presentation
\[
  V\;\simeq\;\colim_{z\in I}\yo_{\cH_B^{\mathrm{in}}}(A_z,u_z)
  \qquad\text{in }\PSh(\cH_B^{\mathrm{in}}).
\]
Since $\widetilde W$ lies in the essential image of the fully faithful functor $(\iota_B)_!$, the counit $(\iota_B)_!V\to\widetilde W$ is an equivalence.
Applying $(\iota_B)_!$ sends $\yo_{\cH_B^{\mathrm{in}}}(A_z,u_z)$ to the representable augmentation $\yo A_z\to G_B$ classifying $u_z\colon\rho_n A_z\inertto B$.
For every morphism $f\colon(A_z,u_z)\to(A_{z'},u_{z'})$ in $\cH_B^{\mathrm{in}}$, we have $u_{z'}\circ\rho_n(f)\simeq u_z$ with both $u_z,u_{z'}$ inert, so $\rho_n(f)$ is inert by right cancellation (\lk{section*.86}{Proposition\nobreakspace 1.2.15\null \nobreakspace\textup{{\textup  {(iv)}}\null }}) and $f$ is inert in $\cC$ by \lk{lemma.8.1.9}{Lemma\nobreakspace 8.1.9\null }.

Conversely, let $I\to\cH_B^{\mathrm{in}}$, $z\mapsto(A_z,u_z)$, be a small diagram of realized inert augmentations, and put $W=\colim_{z\in I}\yo A_z\to G_B$.
Each representable $\yo A_z\to G_B$ lies in the image of $(\iota_B)_!$, which is closed under small colimits by~\lk{section*.959}{\textup{{\textup  {(i)}}\null }}, so $W\to G_B$ is active-cartesian.
Fix $A\in\Atom_n$ and an inert functor $j\colon\rho_n A\inertto B$.
For every $z\in I$, right cancellation of inert maps shows that every morphism $f\colon A\to A_z$ in $\cC$ with $u_z\circ\rho_n(f)\simeq j$ is inert in $\cC$.
Hence \lk{section*.736}{Proposition\nobreakspace 7.2.38\null \nobreakspace\textup{{\textup  {(i)}}\null }} and \lk{theorem.2.6.2}{Theorem\nobreakspace 2.6.2\null } give the equivalences
\[
  \fib_j\bigl(\yo A_z(A)\to G_B(A)\bigr)
  \;\simeq\;
  \Map_{\cH_B^{\mathrm{in}}}\bigl((A,j),(A_z,u_z)\bigr)
  \;\simeq\;
  \fib_{\Gen(j)}\bigl(\Gen(A_z)(A)\to\Gen(B)(A)\bigr).
\]
By universality of colimits in $\Spa$ \cite[{Corollary~7.7.3.23, \href{https://kerodon.net/tag/05V5}{Tag\nobreakspace 05V5}}]{Lur18} and complete compactness of atoms in $\Cpd_n$ (\lk{lemma.3.3.13}{Lemma\nobreakspace 3.3.13\null }), taking the colimit over $z\in I$ yields the equivalence
\[
  \fib_j\bigl(W(A)\to G_B(A)\bigr)
  \;\simeq\;
  \fib_{\Gen(j)}\Bigl(\bigl(\colim_{z\in I}\Gen(A_z)\bigr)(A)\longrightarrow\Gen(B)(A)\Bigr).
\]
By \lk{theorem.3.3.12}{Theorem\nobreakspace 3.3.12\null }, these fibres are contractible for all $A\in\Atom_n$ and all inert $j\colon\rho_n A\inertto B$ if and only if $\colim_{z\in I}\Gen(A_z)\xrightarrow{\simeq}\Gen(B)$ in $\Cpd_n$.
\end{proof}

\needspace{6\baselineskip}
\begin{lemma}[Closure and comparison of realized presentations]
\label{lem:amb-realized-presentation-closure}
Let $n\geq0$ and write $\cC=\Mol_n^+$, with \lk{definition.8.6.13}{Definition\nobreakspace 8.6.13\null }.
\begin{enumerate}[label=\textup{(\roman*)}]
  \item\ilb{item:amb-realized-presentation-closure-inert}
  If $W\to G_B$ is a realized presentation and $j\colon B'\inertto B$ is an inert functor in $\Free_n$, then $W\times_{G_B}G_{B'}\to G_{B'}$ is a realized presentation.
  If $B\simeq\colim_{z\in I}B_z$ is a small colimit in $\Catn{n}$ of an inert diagram in $\Free_n$ with $\colim_{z\in I}\Gen(B_z)\xrightarrow{\simeq}\Gen(B)$ in $\Cpd_n$, and $z\mapsto(B_z,W_z)$ is a diagram in $\cG_{n,\mathrm{real}}$ over $z\mapsto B_z$, then $\colim_{z\in I}W_z\to G_B$ is a realized presentation.
  \item\ilb{item:amb-realized-presentation-closure-active}
  If $g\colon B\actto B'$ is an active functor in $\Free_n$ and $(B,W)\in\cG_{n,\mathrm{real}}$, then $\sR_{B'}(W\to G_B\xrightarrow{G_g}G_{B'})$ belongs to $\cG_{n,\mathrm{real}}$.
  \item\ilb{item:amb-realized-presentation-closure-comparison}
  For every generalized presentation $(W\to \yo P)\in\cG_n$ (\lk{definition.8.3.16}{Definition\nobreakspace 8.3.16\null }), the composite $W\to \yo P\to G_{\rho_n P}$ belongs to $\cG_{n,\mathrm{real}}$.
  Conversely, for every $(B,W)\in\cG_{n,\mathrm{real}}$, every $P\in\cC$, and every inert functor $j\colon\rho_n P\inertto B$, the pullback $W_P=W\times_{G_B}\yo P\to \yo P$ along $\yo P\to G_{\rho_n P}\xrightarrow{G_j}G_B$ belongs to $\cG_n$.
  In particular, for every small inert cocone $(B_z\inertto B)_{z\in I}$ in $\cC$ with $\colim_{z\in I}\Gen(B_z)\xrightarrow{\simeq}\Gen(B)$ and every diagram $z\mapsto(W_z\to\yo B_z)$ in $\cG_n$ lifting $z\mapsto B_z$, the map $\colim_{z\in I}W_z\to\yo B$ induced by the cocone belongs to $\cG_n$.
  \item\ilb{item:amb-realized-presentation-closure-descent}
  For every $0\leq m\leq n$, every $B\in\Free_m\hookrightarrow\Free_n$, and every $(B,W)\in\cG_{n,\mathrm{real}}$, every representable $A_z$ in the canonical inert-representable presentation $W\simeq\colim_{z\in I}\yo A_z$ of \lk{section*.960}{Lemma\nobreakspace 8.6.14\null \nobreakspace\textup{{\textup  {(ii)}}\null }} lies in the essential image of $J_m^n\colon\Mol_m^+\hookrightarrow\Mol_n^+$, and the counit $(J_m^n)_!(J_m^n)^*W\to W$ (\lk{proposition.8.2.36}{Proposition\nobreakspace 8.2.36\null }) is an equivalence in $\PSh(\cC)$.
  \item\ilb{item:amb-realized-presentation-closure-reversal}
  For every $1\leq k\leq n$ and every $(A,P)\in\cG_{n,\mathrm{real}}$ with $A\in\Free_k\hookrightarrow\Free_n$, the presheaf
  \[
    P^{\opd{k}}=(J_k^n)_!\bigl((-)^{\opd{k}}_{\Mol_k^+}\bigr)_!(J_k^n)^*P
  \]
  (\lk{lemma.8.5.8}{Lemma\nobreakspace 8.5.8\null }) admits a canonical augmentation $P^{\opd{k}}\to G_{A^{\opd{k}}}$ placing $(A^{\opd{k}},P^{\opd{k}})$ in $\cG_{n,\mathrm{real}}$, functorially on arbitrary morphisms of such pairs $(A,P)$.
\end{enumerate}
\end{lemma}
\begin{proof}[prf:amb-realized-presentation-closure]
When $n=0$, every realized presentation is an equivalence $W\xrightarrow{\simeq}B$ in $\Spa=\Cpd_0$; assertions~\lk{section*.962}{\textup{{\textup  {(i)}}\null }}--\lk{section*.965}{\textup{{\textup  {(iv)}}\null }} follow, and assertion~\lk{section*.966}{\textup{{\textup  {(v)}}\null }} is vacuous.
Assume $n\geq1$.

\emph{Assertion~\lk{section*.962}{\textup{{\textup  {(i)}}\null }}.}
Pulling back $W\to G_B$ along $G_j\colon G_{B'}\to G_B$ preserves active-cartesianness by pullback pasting.
For every $A\in\Atom_n$ and inert $k\colon\rho_n A\inertto B'$, the fibre over $k$ equals the contractible fibre of $W\to G_B$ over the inert composite $j\circ k\colon\rho_n A\inertto B$.
For inert gluing, realizing the computad colimit exhibits the ambient colimit with inert legs $j_z\colon B_z\inertto B$ (\lk{theorem.2.6.2}{Theorem\nobreakspace 2.6.2\null }, \lk{lemma.2.1.7}{Lemma\nobreakspace 2.1.7\null }).
By \lk{section*.959}{Lemma\nobreakspace 8.6.14\null \nobreakspace\textup{{\textup  {(i)}}\null }}, each composite $W_z\to G_{B_z}\xrightarrow{G_{j_z}}G_B$ is active-cartesian, and active-cartesian augmentations are closed under small colimits, so $W=\colim_{z\in I}W_z\to G_B$ is active-cartesian.
Fix $A\in\Atom_n$ and an inert functor $j\colon\rho_n A\inertto B$.
By right cancellation of inert maps and \lk{theorem.2.6.2}{Theorem\nobreakspace 2.6.2\null }, the fibre of $G_{B_z}(A)\to G_B(A)$ over $j$ identifies with $\fib_{\Gen(j)}(\Gen(B_z)(A)\to\Gen(B)(A))$.
Over every point $k\colon\rho_n A\inertto B_z$ of that fibre, the map $W_z(A)\to G_{B_z}(A)$ has contractible fibre, so we obtain an equivalence
\[
  \fib_j\bigl(W_z(A)\to G_B(A)\bigr)
  \xrightarrow{\ \simeq\ }
  \fib_{\Gen(j)}\bigl(\Gen(B_z)(A)\to\Gen(B)(A)\bigr).
\]
By universality of colimits in $\Spa$ \cite[{Corollary~7.7.3.23, \href{https://kerodon.net/tag/05V5}{Tag\nobreakspace 05V5}}]{Lur18} and \lk{lemma.3.3.13}{Lemma\nobreakspace 3.3.13\null },
\[
  \fib_j\bigl(W(A)\to G_B(A)\bigr)
  \;\simeq\;
  \fib_{\Gen(j)}\Bigl(\bigl(\colim_{z\in I}\Gen(B_z)\bigr)(A)\longrightarrow\Gen(B)(A)\Bigr)
  \;\simeq\;\ast.
\]
Hence $W\to G_B$ belongs to $\cG_{n,\mathrm{real}}$.

\emph{Assertion~\lk{section*.963}{\textup{{\textup  {(ii)}}\null }}.}
By \lk{section*.960}{Lemma\nobreakspace 8.6.14\null \nobreakspace\textup{{\textup  {(ii)}}\null }}, write $W\simeq\colim_{z\in I}\yo A_z$ over $G_B$ with inert maps $u_z\colon\rho_n A_z\inertto B$.
The same assertion gives $\colim_{z\in I}\Gen(A_z)\xrightarrow{\simeq}\Gen(B)$.
Because $\sR_{B'}$ preserves small colimits (\lk{section*.959}{Lemma\nobreakspace 8.6.14\null \nobreakspace\textup{{\textup  {(i)}}\null }}), $\sR_{B'}(W\to G_B\to G_{B'})$ is the colimit over $z\in I$ of the representables $\yo A'_z\to G_{B'}$, where $\rho_n A_z\xactto\rho_n A'_z\xinertto B'$ is the active--inert factorization of $g\circ u_z$.
Since $\colim_{z\in I}\rho_n A_z\simeq B$ (\lk{lemma.2.1.7}{Lemma\nobreakspace 2.1.7\null }, \lk{theorem.2.6.2}{Theorem\nobreakspace 2.6.2\null }) and $g\colon B\actto B'$ is active, \lk{lemma.3.1.12}{Lemma\nobreakspace 3.1.12\null } gives $\colim_{z\in I}\Gen(A'_z)\xrightarrow{\simeq}\Gen(B')$ in $\Cpd_n$.
Applying \lk{section*.960}{Lemma\nobreakspace 8.6.14\null \nobreakspace\textup{{\textup  {(ii)}}\null }} places $\sR_{B'}(W\to G_B\to G_{B'})$ in $\cG_{n,\mathrm{real}}$.

\emph{Assertion~\lk{section*.964}{\textup{{\textup  {(iii)}}\null }}.}
For $P\in\cC$, the canonical map $\yo P\to G_{\rho_n P}$ is active-cartesian by \lk{lemma.8.1.6}{Lemma\nobreakspace 8.1.6\null }.
For every $A\in\Atom_n$ and inert $j\colon\rho_n A\inertto\rho_n P$, its fibre over $j$ is contractible by \lk{lemma.8.1.9}{Lemma\nobreakspace 8.1.9\null }, \lk{section*.736}{Proposition\nobreakspace 7.2.38\null \nobreakspace\textup{{\textup  {(i)}}\null }}, and \lk{theorem.2.6.2}{Theorem\nobreakspace 2.6.2\null }.
Hence for $(W\to \yo P)\in\cG_n$, pullback pasting shows that $W\to \yo P\to G_{\rho_n P}$ is active-cartesian with contractible inert atomic fibres, so it lies in $\cG_{n,\mathrm{real}}$.
Conversely, let $(B,W)\in\cG_{n,\mathrm{real}}$ and let $j\colon\rho_n P\inertto B$ be inert.
Then $W_P=W\times_{G_B}\yo P\to \yo P$ is active-cartesian by pullback pasting; for every $A\in\Atom_n$ and inert $k\colon A\inertto P$, its fibre over $k$ equals the contractible fibre of $W\to G_B$ over the inert composite $j\circ\rho_n(k)\colon\rho_n A\inertto B$, so $W_P\to \yo P$ belongs to $\cG_n$.
For the inert-cocone gluing claim, compose each $W_z\to \yo B_z$ with $\yo B_z\to G_{\rho_n B_z}$ and apply~\lk{section*.962}{\textup{{\textup  {(i)}}\null }} to obtain a realized presentation $W=\colim_{z\in I}W_z\to G_{\rho_n B}$.
Because $\yo B\to G_{\rho_n B}$ is active-cartesian with contractible inert atomic fibres, pullback pasting on $W\to \yo B\to G_{\rho_n B}$ shows that $W\to \yo B$ belongs to $\cG_n$.

\emph{Assertion~\lk{section*.965}{\textup{{\textup  {(iv)}}\null }}.}
Write $W\simeq\colim_{z\in I}\yo A_z$ over $G_B$ with realized inert maps $u_z\colon\rho_n A_z\inertto B$ by \lk{section*.960}{Lemma\nobreakspace 8.6.14\null \nobreakspace\textup{{\textup  {(ii)}}\null }}.
Since $B\in\Free_m$ has $\Gen_d(B)=\varnothing$ for $d>m$ and $u_z$ realizes a computad map $\Gen(A_z)\to\Gen(B)$ (\lk{theorem.2.6.2}{Theorem\nobreakspace 2.6.2\null }), we have $\Gen_d(A_z)=\varnothing$ for $d>m$.
By \lk{proposition.3.2.5}{Proposition\nobreakspace 3.2.5\null } and \lk{section*.877}{Proposition\nobreakspace 8.2.36\null \nobreakspace\textup{{\textup  {(i)}}\null }}, every $A_z$ lies in the essential image of the fully faithful functor $J_m^n\colon\Mol_m^+\hookrightarrow\Mol_n^+$, so $(J_m^n)_!(J_m^n)^*(\yo A_z)\xrightarrow{\simeq}\yo A_z$.
Since $(J_m^n)_!$ and $(J_m^n)^*$ preserve all small colimits, $(J_m^n)_!(J_m^n)^*W\xrightarrow{\simeq}W$.

\emph{Assertion~\lk{section*.966}{\textup{{\textup  {(v)}}\null }}.}
Set $K=J_k^n\circ(-)^{\opd{k}}_{\Mol_k^+}\colon\Mol_k^+\to\Mol_n^+$.
By \lk{section*.931}{Lemma\nobreakspace 8.5.8\null \nobreakspace\textup{{\textup  {(i)}}\null }} and \lk{section*.878}{Proposition\nobreakspace 8.2.36\null \nobreakspace\textup{{\textup  {(ii)}}\null }}, we have $\rho_n\circ K\simeq\iota_{k,n}\circ(-)^{\opd{k}}\circ\rho_k$.
Because $(-)^{\opd{k}}$ is an involutive autoequivalence of $\Catn{k}$ preserving $\Free_k$ (\lk{definition.4.2.1}{Definition\nobreakspace 4.2.1\null }, \lk{section*.358}{Proposition\nobreakspace 4.2.2\null \nobreakspace\textup{{\textup  {(ii)}}\null }}), for every $X\in\Mol_k^+$ we obtain the natural equivalence
\[
  \bigl((J_k^n)^*G_A\bigr)(X)
  =\Map_{\Catn{k}}(\rho_k X,A)
  \xrightarrow{\ \simeq\ }
  \Map_{\Catn{k}}\bigl((\rho_k X)^{\opd{k}},A^{\opd{k}}\bigr)
  \simeq\bigl(K^*G_{A^{\opd{k}}}\bigr)(X),
\]
functorial on all morphisms in $\Free_k$.
Composing $(J_k^n)^*P\to(J_k^n)^*G_A$ with this equivalence and transposing across $K_!\dashv K^*$ defines the functorial augmentation $P^{\opd{k}}=K_!(J_k^n)^*P\to G_{A^{\opd{k}}}$.
Write $P\simeq\colim_{z\in I}\yo A_z$ over $G_A$ with realized inert maps $u_z\colon\rho_n A_z\inertto A$ and $\colim_z\Gen(A_z)\xrightarrow{\simeq}\Gen(A)$ (\lk{section*.960}{Lemma\nobreakspace 8.6.14\null \nobreakspace\textup{{\textup  {(ii)}}\null }}).
By~\lk{section*.965}{\textup{{\textup  {(iv)}}\null }}, each $A_z$ has the form $J_k^n\widetilde A_z$ ($\widetilde A_z\in\Mol_k^+$) with $\tilde u_z\colon\rho_k\widetilde A_z\inertto A$.
Because $(J_k^n)^*$ and $K_!$ preserve small colimits and $(J_k^n)^*(\yo J_k^n\widetilde A_z)\simeq \yo\widetilde A_z$ (\lk{section*.877}{Proposition\nobreakspace 8.2.36\null \nobreakspace\textup{{\textup  {(i)}}\null }}), we obtain the presentation
\[
  P^{\opd{k}}\;\simeq\;\colim_{z\in I}\yo\bigl(J_k^n(\widetilde A_z^{\opd{k}})\bigr)
  \qquad\textnormal{over }G_{A^{\opd{k}}},
\]
with inert augmentations $\tilde u_z^{\opd{k}}\colon(\rho_k\widetilde A_z)^{\opd{k}}\inertto A^{\opd{k}}$ (\lk{section*.358}{Proposition\nobreakspace 4.2.2\null \nobreakspace\textup{{\textup  {(ii)}}\null }}).
Since $(-)^{\opd{k}}$ induces an autoequivalence of $(\Free_k)^{\Inert}\simeq\Cpd_k$ (\lk{theorem.2.6.2}{Theorem\nobreakspace 2.6.2\null }), it preserves computad colimits, so $\colim_z\Gen(\widetilde A_z^{\opd{k}})\xrightarrow{\simeq}\Gen(A^{\opd{k}})$.
Applying \lk{section*.960}{Lemma\nobreakspace 8.6.14\null \nobreakspace\textup{{\textup  {(ii)}}\null }} places $(A^{\opd{k}},P^{\opd{k}})$ in $\cG_{n,\mathrm{real}}$.
\end{proof}

\needspace{6\baselineskip}
\subsection{Realized endpoint strips and cancellation}
\label{subsec:amb-endpoint-strips}

We next construct coherent realized presentations on reduced Gray cylinders and on the six endpoint-substituted strip configurations, and extend cancellation to realized presentations; the iterated ambient cancellation tower follows in \lk{construction.8.7.16}{Construction\nobreakspace 8.7.16\null }, once strip systems are indexed by morphisms of $\cB_k(F)$.

\begin{convention}[Degree-zero reduced cylinders]
\label{conv:amb-reduced-cylinder-zero}
For $j=0$ and $m\geq0$, extend \lk{construction.8.2.18}{Construction\nobreakspace 8.2.18\null } and \lk{construction.8.2.19}{Construction\nobreakspace 8.2.19\null } to $\Catn{0}=\Spa$ by setting $\overline{\Cyl}_0^{(m)}(D)=D$, $\overline{\pi}_{\mathrm{cyl}}=\id_D$, and $\overline{\operatorname{end}}_m^{(s)}=\id_D$ for all $0\leq s\leq m$.
For every $i\geq1$ and $D\in\Catn{0}\hookrightarrow\Catn{i}$, we have $D_{\leq0}=D$, so $\overline{\Cyl}_i^{(m)}(D)\simeq D=\overline{\Cyl}_0^{(m)}(D)$.
\end{convention}

\begin{lemma}[Pullback presentations on reduced cylinders]
\label{lem:amb-cylinder-pullback}
Let $0\leq j<n$ and $m\geq0$, with \lk{convention.8.6.16}{Convention\nobreakspace 8.6.16\null }.
For every $(D,M)\in\cG_{n,\mathrm{real}}$ with $D\in\Free_j\hookrightarrow\Free_n$, define the pullback in $\PSh(\Mol_n^+)$ along $G_{\overline{\pi}_{\mathrm{cyl}}}\colon G_{\overline{\Cyl}_j^{(m)}(D)}\to G_D$,
\[
  P_m(D,M)=G_{\overline{\Cyl}_j^{(m)}(D)}\mathop{\times}_{G_D}M\longrightarrow G_{\overline{\Cyl}_j^{(m)}(D)}.
\]
Then $P_m(D,M)$ belongs to $\cG_{n,\mathrm{real}}$, functorially in $(D,M)$ and $[m]\in\Delta$.
In particular, its endpoint maps from $M$, crushing collapse to $M$, half-cylinder maps, and middle-face map form coherent diagrams covering the structure maps of \lk{construction.8.2.19}{Construction\nobreakspace 8.2.19\null }.
\end{lemma}
\begin{proof}[prf:amb-cylinder-pullback]
If $j=0$, then $\overline{\pi}_{\mathrm{cyl}}=\id_D$ and $P_m(D,M)\simeq M$ is a realized presentation.
Assume $1\leq j<n$.
Active-cartesianness of $P_m(D,M)\to G_{\overline{\Cyl}_j^{(m)}(D)}$ follows from active-cartesianness of $M\to G_D$ by pullback pasting.

Fix a $d$-atom $A\in\Atom_n$ ($0\leq d\leq n$) and an inert functor $u\colon\rho_n A\inertto\overline{\Cyl}_j^{(m)}(D)$.
By \lk{theorem.2.6.2}{Theorem\nobreakspace 2.6.2\null } and \lk{theorem.3.3.12}{Theorem\nobreakspace 3.3.12\null }, $u$ classifies a $d$-generator $e\in\Gen_d(\overline{\Cyl}_j^{(m)}(D))$.
By \lk{section*.858}{Lemma\nobreakspace 8.2.25\null \nobreakspace\textup{{\textup  {(i)}}\null }}, there are three cases.
\begin{enumerate}[label=\textup{(\arabic*)}]
  \item\ilb{item:amb-cyl-pb-zero}
  If $d=0$, then $A\simeq J_0^n c_0$, $\overline{\pi}_{\mathrm{cyl}}$ fixes $\Gen_0(D)$, and $\overline{\pi}_{\mathrm{cyl}}\circ u$ is inert into $D$.
  \item\ilb{item:amb-cyl-pb-copy}
  If $d\geq1$ and $e$ is a vertex-copy generator $(e_d,s)\in\Gen_d(D)\times\{0,\ldots,m\}$, then $u$ factors as
  \[
    \rho_n A\xinertto[u_0]D\xinertto[\overline{\operatorname{end}}_m^{(s)}]\overline{\Cyl}_j^{(m)}(D),
  \]
  so $\overline{\pi}_{\mathrm{cyl}}\circ u\simeq u_0$ is inert atomic.
  \item\ilb{item:amb-cyl-pb-cyl}
  If $d\geq2$ and $e$ is a cylinder generator $(e_{d-1},r)\in\Gen_{d-1}(D)\times\{1,\ldots,m\}$, let $u'\colon\rho_n A'\inertto D$ be the atomic support of $e_{d-1}$ (\lk{proposition.3.3.4}{Proposition\nobreakspace 3.3.4\null }), where $A'\in\Atom_n$ is a $(d-1)$-atom.
  By \lk{section*.863}{Proposition\nobreakspace 8.2.26\null \nobreakspace\textup{{\textup  {(ii)}}\null }}, \lk{section*.858}{Lemma\nobreakspace 8.2.25\null \nobreakspace\textup{{\textup  {(i)}}\null }}, and iterated ordinal gluing (\lk{section*.860}{Lemma\nobreakspace 8.2.25\null \nobreakspace\textup{{\textup  {(iii)}}\null }}), $\overline{\Cyl}_{d-1}(A')$ is a $d$-atom mapping inertly into $\overline{\Cyl}_j^{(m)}(D)$ via the $r$-th edge $[1]\to[m]$ and $\overline{\Cyl}_j^{(m)}(u')$ with top generator $e$.
  Active--inert uniqueness (\lk{section*.88}{Proposition\nobreakspace 1.2.15\null \nobreakspace\textup{{\textup  {(vi)}}\null }}) identifies $u$ with this inert functor up to equivalence of marked sources.
  By naturality of crushing, $\overline{\pi}_{\mathrm{cyl}}\circ u\simeq u'\circ\overline{\pi}_{\mathrm{cyl},A'}$ under this identification.
  By \lk{section*.864}{Proposition\nobreakspace 8.2.26\null \nobreakspace\textup{{\textup  {(iii)}}\null }} and \lk{section*.862}{Proposition\nobreakspace 8.2.26\null \nobreakspace\textup{{\textup  {(i)}}\null }}, $\overline{\pi}_{\mathrm{cyl},A'}\colon\rho_n A\actto\rho_n A'$ is active and preserves identity-extended atomic marks, so \lk{lemma.8.1.7}{Lemma\nobreakspace 8.1.7\null } lifts $\overline{\pi}_{\mathrm{cyl},A'}$ to an active morphism $q\colon A\actto A''$ in $\Mol_n^+$ with $\rho_n A''\simeq\rho_n A'$.
  By \lk{section*.864}{Proposition\nobreakspace 8.2.26\null \nobreakspace\textup{{\textup  {(iii)}}\null }} and \lk{convention.7.2.37}{Convention\nobreakspace 7.2.37\null }, $\overline{\pi}_{\mathrm{cyl},A'}\circ p_A\simeq a_{A'}\circ\walkingid^{n-d+1}=p_{A'}$.
  Hence $A''\simeq A'$ by the essential-surjectivity step of \lk{lemma.8.1.7}{Lemma\nobreakspace 8.1.7\null }, and we write $q\colon A\actto A'$.
\end{enumerate}
In every case, $\overline{\pi}_{\mathrm{cyl}}\circ u$ factors as $\rho_n A\xactto[\rho_n q]\rho_n A'\xinertto[u']D$ for an active morphism $q\colon A\actto A'$ in $\Mol_n^+$ (with $q=\id_A$ in cases~\lk{section*.969}{\textup{{\textup  {(1)}}\null }}--\lk{section*.970}{\textup{{\textup  {(2)}}\null }}) and an inert atomic functor $u'\colon\rho_n A'\inertto D$.
By active-cartesianness of $M\to G_D$,
\[
  \fib_u\bigl(P_m(D,M)(A)\to G_{\overline{\Cyl}_j^{(m)}(D)}(A)\bigr)
  \;\simeq\;
  \fib_{\overline{\pi}_{\mathrm{cyl}}\circ u}\bigl(M(A)\to G_D(A)\bigr)
  \;\simeq\;
  \fib_{u'}\bigl(M(A')\to G_D(A')\bigr)
  \;\simeq\;\ast.
\]
Hence $P_m(D,M)$ belongs to $\cG_{n,\mathrm{real}}$.
Functoriality in $(D,M)$ and $[m]\in\Delta$ follows from functoriality of $\overline{\Cyl}_j^{(-)}$ and naturality of $\overline{\pi}_{\mathrm{cyl}}\colon\overline{\Cyl}_j^{(-)}\Rightarrow\iota$ (\lk{construction.8.2.19}{Construction\nobreakspace 8.2.19\null }).
\end{proof}

\begin{lemma}[Generator criterion for inert functors between free categories]
\label{lem:amb-inert-generator-criterion}
Let $n\geq1$, let $X,Y\in\Cpd_n$, and let $\psi\colon\Free X\to\Free Y$ be a functor in $\Catn{n}$.
Suppose that for every $1\leq d\leq n$ there is a map of spaces $g_d\colon\Gen_d(X)\to\Gen_d(Y)$ such that $\psi_*\circ\gamma_{X,d}\simeq\gamma_{Y,d}\circ g_d$ in $\Map(\Gen_d(X),\Map(c_d,\Free Y))$ (\lk{definition.2.1.8}{Definition\nobreakspace 2.1.8\null }).
Then $\psi$ is inert in $\Free_n$ and lifts to a computad map $\chi\colon X\to Y$ with $\Gen_d(\chi)\simeq g_d$ for every $1\leq d\leq n$.
\end{lemma}
\begin{proof}[prf:amb-inert-generator-criterion]
We prove by induction on $0\leq d\leq n$ that $\psi_{\leq d}\simeq\Free(\chi_d)$ for a computad map $\chi_d\colon X_{\leq d}\to Y_{\leq d}$ with $\Gen_k(\chi_d)\simeq g_k$ for all $1\leq k\leq d$.
At $d=0$, $\psi_{\leq0}\colon\Gen_0(X)\to\Gen_0(Y)$ lies in $\Cpd_0=\Spa$ (\lk{corollary.2.4.1}{Corollary\nobreakspace 2.4.1\null }).

For $1\leq d\leq n$, set $B_d=\Map(\Gen_d(X),\Map(\partial c_d,\Free Y_{\leq d-1}))$.
Mapping the defining cell-attachment pushout of $\Free X_{\leq d}$ (\lk{definition.2.1.2}{Definition\nobreakspace 2.1.2\null }) into $\Free Y_{\leq d}$ and applying \lk{section*.72}{Lemma\nobreakspace 1.1.29\null \nobreakspace\textup{{\textup  {(iii)}}\null }} and \lk{corollary.2.4.1}{Corollary\nobreakspace 2.4.1\null } gives the pullback identification
\[
  \Map(\Free X_{\leq d},\Free Y_{\leq d})
  \;\simeq\;
  \Map(\Free X_{\leq d-1},\Free Y_{\leq d-1})
  \mathop{\times}_{B_d}
  \Map\bigl(\Gen_d(X),\Map(c_d,\Free Y_{\leq d})\bigr).
\]
Comparing this with \lk{lemma.2.1.3}{Lemma\nobreakspace 2.1.3\null } (\lk{equation.2.1}{Equation\nobreakspace 2.1\null }), the functor $\Free$ on $\Map_{\Cpd_d}(X_{\leq d},Y_{\leq d})$ fits into the comparison of pullbacks over $\id_{B_d}$,
\[
  \dg{123}{341.77563pt}{29.13885pt}{29.13885pt}
\]
The left vertical arrow is a monomorphism by \lk{theorem.2.6.2}{Theorem\nobreakspace 2.6.2\null }, and the right vertical arrow is a monomorphism by \lk{corollary.2.4.22}{Corollary\nobreakspace 2.4.22\null }.
Because a fibre product of monomorphisms over $\id_{B_d}$ is the pullback of their product monomorphism, a point of $\Map(\Free X_{\leq d},\Free Y_{\leq d})$ lifts (uniquely up to contractible choice) to $\Map_{\Cpd_d}(X_{\leq d},Y_{\leq d})$ if and only if its two projections lie in the respective images.
By the induction hypothesis and the equivalence $\psi_*\circ\gamma_{X,d}\simeq\gamma_{Y,d}\circ g_d$ (identified in $\Map\bigl(\Gen_d(X),\Map(c_d,\Free Y_{\leq d})\bigr)$ by \lk{corollary.2.4.1}{Corollary\nobreakspace 2.4.1\null }), both projections lift.
This produces $\chi_d$ with $\Gen_d(\chi_d)\simeq g_d$.
At $d=n$, \lk{theorem.2.6.2}{Theorem\nobreakspace 2.6.2\null } shows that $\psi\simeq\Free(\chi_n)$ is inert.
\end{proof}

\needspace{6\baselineskip}
\begin{lemma}[Free-category mixed pushouts at degree $0$]
\label{lem:amb-free-mixed-pushout}
Let $n\geq1$, let $K,L,M\in\Cpd_n$, let $h\colon K\to L$ be a computad morphism such that $\Gen_d(h)$ is a monomorphism of spaces for every $1\leq d\leq n$ (with complementary summands $\Gen_d(L)\simeq\Gen_d(K)\amalg C_d$, \lk{lemma.1.1.5}{Lemma\nobreakspace 1.1.5\null }), and let $f\colon\Free K\to\Free M$ be a functor in $\Catn{n}$.
Form the pushout $Y'=\Free M\amalg_{\Free K}\Free L$ in $\Catn{n}$ with legs $\bar f\colon\Free L\to Y'$ and $\bar h\colon\Free M\to Y'$.
\begin{enumerate}[label=\textup{(\roman*)}]
  \item\ilb{item:amb-free-mixed-pushout-free}
  $Y'\in\Free_n$ and $\bar h\colon\Free M\inertto Y'$ is inert; if $f$ is active, then $\bar f\colon\Free L\actto Y'$ is active.
  \item\ilb{item:amb-free-mixed-pushout-generators}
  One has $\Gen_0(Y')\simeq\Gen_0(M)\amalg_{\Gen_0(K)}\Gen_0(L)$, and for every $1\leq d\leq n$, there is an equivalence $\Gen_d(Y')\simeq\Gen_d(M)\amalg C_d$ under which $\Gen_d(\bar h)$ is the summand inclusion and $\bar f_*\circ\gamma_{L,d}|_{C_d}\simeq\gamma_{Y',d}|_{C_d}$ (\lk{definition.2.1.8}{Definition\nobreakspace 2.1.8\null }).
  \item\ilb{item:amb-free-mixed-pushout-disjoint}
  Let $h'\colon K'\to L$ be a computad morphism such that for every $1\leq d\leq n$, $\Gen_d(h')$ is a monomorphism with image disjoint from $\Gen_d(h)$.
  Then $\bar f\circ\Free h'\colon\Free K'\inertto Y'$ is inert, and for every $1\leq d\leq n$ the map $\Gen_d(\bar f\circ\Free h')$ is a monomorphism factoring through $C_d\subseteq\Gen_d(Y')$.
  \item\ilb{item:amb-free-mixed-pushout-inert-span}
  Given a morphism of such spans from $(f_1,h_1)$ to $(f_2,h_2)$ whose components $u\colon\Free K_1\inertto\Free K_2$, $v\colon\Free L_1\inertto\Free L_2$, and $w\colon\Free M_1\inertto\Free M_2$ are inert and satisfy $\Gen_d(v)(C_d^{(1)})\subseteq C_d^{(2)}$ for every $1\leq d\leq n$, the induced pushout functor $\phi\colon Y'_1\to Y'_2$ is inert in $\Free_n$, and for every $1\leq d\leq n$ we have $\Gen_d(\phi)\simeq\Gen_d(w)\amalg\Gen_d(v)|_{C_d^{(1)}}$.
\end{enumerate}
\end{lemma}
\begin{proof}[prf:amb-free-mixed-pushout]
\emph{Assertions~\lk{section*.973}{\textup{{\textup  {(i)}}\null }} and~\lk{section*.974}{\textup{{\textup  {(ii)}}\null }}.}
Under \lk{corollary.2.4.1}{Corollary\nobreakspace 2.4.1\null }, $f_{\leq0}$ is a morphism $K_{\leq0}\to M_{\leq0}$ in $\Cpd_0=\Spa$.
Form $N_0=L_{\leq0}\amalg_{K_{\leq0}}M_{\leq0}$ in $\Cpd_0$ and $N^{(0)}=N_0\amalg_{M_{\leq0}}M$ in $\Cpd_n$ (\lk{lemma.2.1.7}{Lemma\nobreakspace 2.1.7\null }).
Because $\Free$ and $\Gen_d$ preserve small colimits (\lk{lemma.2.1.7}{Lemma\nobreakspace 2.1.7\null }), the pushout
\[
  Y_0=(\Free L_{\leq0})\mathop{\amalg}_{\Free K_{\leq0}}(\Free M)
  \;\simeq\;\Free(N_0)\mathop{\amalg}_{\Free M_{\leq0}}(\Free M)
  \;\simeq\;\Free(N^{(0)})
\]
belongs to $\Free_n$, has $\Gen_0(Y_0)\simeq\Gen_0(M)\amalg_{\Gen_0(K)}\Gen_0(L)$ and $\Gen_d(M)\xrightarrow{\simeq}\Gen_d(Y_0)$ for $1\leq d\leq n$, and receives an inert leg $\Free M\inertto Y_0$ (\lk{theorem.2.6.2}{Theorem\nobreakspace 2.6.2\null }).
Put $L'=L_{\leq0}\amalg_{K_{\leq0}}K$ in $\Cpd_n$.
By \lk{lemma.2.1.7}{Lemma\nobreakspace 2.1.7\null }, $L'\to L$ is an equivalence on $\Gen_0$ and equals $\Gen_d(h)$ on $\Gen_d$ for $1\leq d\leq n$.
Hence $L'\to L$ is a monomorphism on $\Gen_d$ for every $0\leq d\leq n$ with $\Gen_0(L\setminus L')=\varnothing$ and $\Gen_d(L\setminus L')=C_d$ for $1\leq d\leq n$.
The pushout maps $\Free L_{\leq0}\to Y_0$ and $\Free K\xrightarrow{f}\Free M\to Y_0$ agree on $\Free K_{\leq0}$.
They induce a map $f'\colon\Free L'\to Y_0$, and pushout pasting along $\Free K_{\leq0}\to\Free K\to\Free L'$ identifies $Y'\simeq Y_0\amalg_{\Free L'}\Free L$.
If $f$ is active, then its cobase change $f'$ along $\Free K\to\Free L'$ is active (\lk{section*.90}{Corollary\nobreakspace 1.2.16\null \nobreakspace\textup{{\textup  {(i)}}\null }}).
Applying \lk{proposition.2.8.4}{Proposition\nobreakspace 2.8.4\null } to $L'\to L$ and $f'\colon\Free L'\to Y_0$ gives $Y'\in\Free_n$, inertness of $Y_0\inertto Y'$, activity of $\bar f$ when $f$ is active, and the generator decomposition and generator-map identification of~\lk{section*.974}{\textup{{\textup  {(ii)}}\null }}.
In particular, the composite $\bar h\colon\Free M\inertto Y_0\inertto Y'$ is inert.

\emph{Assertion~\lk{section*.975}{\textup{{\textup  {(iii)}}\null }}.}
For each $1\leq d\leq n$, $\Gen_d(h')$ factors through $C_d\hookrightarrow\Gen_d(L)$ via a monomorphism $u_d\colon\Gen_d(K')\to C_d$.
Set $\psi=\bar f\circ\Free h'$ and $g_d=\mathrm{in}_{C_d}\circ u_d\colon\Gen_d(K')\to\Gen_d(Y')$.
By naturality of $\gamma$ (\lk{definition.2.1.8}{Definition\nobreakspace 2.1.8\null }) and~\lk{section*.974}{\textup{{\textup  {(ii)}}\null }},
\[
  \psi_*\circ\gamma_{K',d}
  \;\simeq\;\bar f_*\circ\gamma_{L,d}\circ\Gen_d(h')
  \;\simeq\;\gamma_{Y',d}\circ(\mathrm{in}_{C_d}\circ u_d)
  =\gamma_{Y',d}\circ g_d.
\]
Applying \lk{lemma.8.6.18}{Lemma\nobreakspace 8.6.18\null } proves~\lk{section*.975}{\textup{{\textup  {(iii)}}\null }}.

\emph{Assertion~\lk{section*.976}{\textup{{\textup  {(iv)}}\null }}.}
For every $1\leq d\leq n$, define $g_d\colon\Gen_d(Y'_1)\to\Gen_d(Y'_2)$ on $\Gen_d(M_1)\amalg C_d^{(1)}$ by $g_d=\Gen_d(w)\amalg\Gen_d(v)|_{C_d^{(1)}}$.
On the summand $\Gen_d(M_1)$, naturality of $\gamma$ along $\phi\circ\bar h_1\simeq\bar h_2\circ w$ gives the equivalences
\[
  \phi_*\circ\gamma_{Y'_1,d}|_{\Gen_d(M_1)}
  \;\simeq\;(\bar h_2\circ w)_*\circ\gamma_{M_1,d}
  \;\simeq\;\gamma_{Y'_2,d}\circ\bigl(\mathrm{in}_{\Gen_d(M_2)}\circ\Gen_d(w)\bigr).
\]
On the summand $C_d^{(1)}$,~\lk{section*.974}{\textup{{\textup  {(ii)}}\null }}, the pushout comparison $\phi\circ\bar f_1\simeq\bar f_2\circ v$ and naturality of $\gamma$ for the inert map $v$ give the equivalences
\[
  \phi_*\circ\gamma_{Y'_1,d}|_{C_d^{(1)}}
  \;\simeq\;(\bar f_2)_*\circ v_*\circ\gamma_{L_1,d}|_{C_d^{(1)}}
  \;\simeq\;(\bar f_2)_*\circ\gamma_{L_2,d}\circ\Gen_d(v)|_{C_d^{(1)}}
  \;\simeq\;\gamma_{Y'_2,d}\circ\bigl(\mathrm{in}_{C_d^{(2)}}\circ\Gen_d(v)|_{C_d^{(1)}}\bigr).
\]
Hence $\phi_*\circ\gamma_{Y'_1,d}\simeq\gamma_{Y'_2,d}\circ g_d$ for every $1\leq d\leq n$.
Applying \lk{lemma.8.6.18}{Lemma\nobreakspace 8.6.18\null } proves~\lk{section*.976}{\textup{{\textup  {(iv)}}\null }}.
\end{proof}

\needspace{6\baselineskip}
\begin{construction}[The six realized endpoint strips]
\label{con:amb-endpoint-strips}
Let $1\leq i<n$, let $F\in\PSh(\Mol_n^+)$, and let $\beta\colon D\actto E$ be an active functor in $\Free_i$ covered by a morphism $v\colon M\to M'$ in $\cG_{n,\mathrm{real}}$ over $F$ with labels $\lambda\colon M\to F$ and $\lambda'\colon M'\to F$ satisfying $\lambda'\circ v\simeq\lambda$.
Consider the six pairs $(m,J)$ and strip-shape tags
\[
  \sC=(1,\varnothing),\quad
  \sU=(1,\{1\}),\quad
  \sV=(1,\{0\}),\quad
  \sT=(1,\{0,1\}),\quad
  \sH=(2,\{1\}),\quad
  \sQ=(2,\{0,2\}).
\]
For each such pair $(m,J)$, form the pushout in $\Catn{i+1}$ along the endpoint inclusions $\overline{\operatorname{end}}_m^{(s)}$ ($s\in J$, \lk{construction.8.2.19}{Construction\nobreakspace 8.2.19\null }),
\begin{equation}\label{eq:amb-strip-target}
  U^{m,J}
  =\overline{\Cyl}_i^{(m)}(D)\mathop{\amalg}_{\coprod\nolimits_{s\in J}D}\Bigl(\coprod_{s\in J}E\Bigr),
\end{equation}
with pushout leg $h_{m,J}\colon\overline{\Cyl}_i^{(m)}(D)\to U^{m,J}$.
Using the relative reflector $\sR$ of \lk{section*.959}{Lemma\nobreakspace 8.6.14\null \nobreakspace\textup{{\textup  {(i)}}\null }} and the pullback presentation $P_m(D,M)$ of \lk{lemma.8.6.17}{Lemma\nobreakspace 8.6.17\null }, define the active-cartesian augmentation
\begin{equation}\label{eq:amb-strip-presentation}
  P^{m,J}
  =\sR_{U^{m,J}}\Bigl(P_m(D,M)\mathop{\amalg}_{\coprod\nolimits_{s\in J}M}\Bigl(\coprod_{s\in J}M'\Bigr)\longrightarrow G_{U^{m,J}}\Bigr),
\end{equation}
where the presheaf pushout is formed in $\PSh(\Mol_n^+)_{/G_{U^{m,J}}}$ along the endpoint maps $M\to P_m(D,M)$ ($s\in J$) and $v\colon M\to M'$.
\end{construction}

\begin{proposition}[Coherent realized endpoint strips]
\label{prop:amb-endpoint-strips}
Let $1\leq i<n$, let $F\in\PSh(\Mol_n^+)$, and let $(U^{m,J},P^{m,J})$ be the six endpoint strips of \lk{construction.8.6.20}{Construction\nobreakspace 8.6.20\null } associated to a labelled active morphism $(\beta,v)\colon(D,M)\to(E,M')$ in $\cG_{n,\mathrm{real}}$ over $F$ with $D,E\in\Free_i$.
\begin{enumerate}[label=\textup{(\roman*)}]
  \item\ilb{item:amb-endpoint-strips-realized}
  If $D,E\in\Free_j$ ($0\leq j\leq i$), then $U^{m,J}\in\Free_{j+1}$, the leg $h_{m,J}\colon\overline{\Cyl}_i^{(m)}(D)\actto U^{m,J}$ is active, every endpoint inclusion ($D\to U^{m,J}$ for $s\notin J$ and $E\to U^{m,J}$ for $s\in J$) is inert, and $P^{m,J}\to G_{U^{m,J}}$ belongs to $\cG_{n,\mathrm{real}}$ with canonical endpoint maps from $M$ ($s\notin J$) and $M'$ ($s\in J$).
  \item\ilb{item:amb-endpoint-strips-collapse}
  Each $(U^{m,J},P^{m,J})$ admits a natural collapse morphism to $(E,M')$ restricting to $\id_{(E,M')}$ on replaced endpoints and to $(\beta,v)$ on unchanged endpoints; for $\sC=(1,\varnothing)$, $(U^{\sC},P^{\sC})$ also admits a natural collapse to $(D,M)$ restricting to $\id_{(D,M)}$ on both endpoints.
  Composing with $\lambda'$ (and $\lambda$ for $\sC$) equips every $P^{m,J}$ with a label in $F$ restricting to $\lambda$ on unchanged endpoints and to $\lambda'$ on replaced endpoints.
  \item\ilb{item:amb-endpoint-strips-maps}
  The ordinal maps $d^2,d^0,d^1\colon[1]\to[2]$ induce coherent half-cylinder morphisms $\sU,\sV\to\sH$ (agreeing on the middle endpoint $(E,M')$) and $\sV,\sU\to\sQ$ (agreeing on the middle endpoint $(D,M)$), together with active middle-face morphisms $\sC\to\sH$ and $\sT\to\sQ$.
  Each half preserves the corresponding outer endpoint presentation, and each middle face preserves both.
  All six maps commute with the collapses to $(E,M')$ and preserve the labels in $F$.
  \item\ilb{item:amb-endpoint-strips-functorial}
  The assignments $(U^{m,J},P^{m,J})$ and all maps of~\lk{section*.979}{\textup{{\textup  {(ii)}}\null }}--\lk{section*.980}{\textup{{\textup  {(iii)}}\null }} are functorial on arbitrary coherent diagrams of labelled active morphisms $(\beta,v)$.
  Moreover, if $(u,w)\colon(\beta_1\colon D_1\actto E_1)\to(\beta_2\colon D_2\actto E_2)$ is a morphism of active arrows in $\Free_i$ with both $u\colon D_1\inertto D_2$ and $w\colon E_1\inertto E_2$ inert, then the induced functor $U^{m,J}(\beta_1)\to U^{m,J}(\beta_2)$ is inert in $\Free_{i+1}$.
\end{enumerate}
\end{proposition}
\begin{proof}[prf:amb-endpoint-strips]
\emph{Assertion~\lk{section*.978}{\textup{{\textup  {(i)}}\null }}.}
If $j=0$, then $D,E\in\Spa=\Free_0$ and $\overline{\Cyl}_i^{(m)}(D)=D$ (\lk{convention.8.6.16}{Convention\nobreakspace 8.6.16\null }).
Because every active map in $\Spa$ is an equivalence (\lk{section*.95}{Lemma\nobreakspace 1.2.17\null \nobreakspace\textup{{\textup  {(iii)}}\null }}), $\beta\colon D\xrightarrow{\simeq}E$ is an equivalence; hence its cobase change $h_{m,J}$ is an equivalence and $U^{m,J}\simeq D\simeq E\in\Free_0\hookrightarrow\Free_1$.
Assume $1\leq j\leq i$.
By \lk{lemma.4.3.20}{Lemma\nobreakspace 4.3.20\null } and \lk{section*.70}{Lemma\nobreakspace 1.1.29\null \nobreakspace\textup{{\textup  {(i)}}\null }}, dimension inclusion carries the pushout of \lk{construction.8.2.18}{Construction\nobreakspace 8.2.18\null } in dimension $j+1$ to the one in dimension $i+1$.
Hence $\overline{\Cyl}_i^{(m)}(D)\simeq\overline{\Cyl}_j^{(m)}(D)\in\Free_{j+1}$.
By \lk{section*.858}{Lemma\nobreakspace 8.2.25\null \nobreakspace\textup{{\textup  {(i)}}\null }} and \lk{section*.864}{Proposition\nobreakspace 8.2.26\null \nobreakspace\textup{{\textup  {(iii)}}\null }}, the endpoints $\overline{\operatorname{end}}_m^{(s)}\colon D\inertto\overline{\Cyl}_j^{(m)}(D)$ ($0\leq s\leq m$) are inert and act by $x\mapsto(x,s)$ on $\Gen_d$ for $1\leq d\leq j$.
These maps are pairwise disjoint monomorphisms, and $\Gen_{j+1}(D)=\varnothing$.
We distinguish three cases according to $|J|$.
\begin{enumerate}[label=\textup{(\arabic*)}]
  \item For $J=\varnothing$ ($\sC$), we have $U^{\sC}=\overline{\Cyl}_j^{(1)}(D)$, so all underlying claims already hold.
  \item For $|J|=1$ ($\sU,\sV,\sH$), applying \lk{lemma.8.6.19}{Lemma\nobreakspace 8.6.19\null }\lk{section*.973}{\textup{{\textup  {(i)}}\null }}--\lk{section*.975}{\textup{{\textup  {(iii)}}\null }} once to $\overline{\operatorname{end}}_m^{(s)}$ ($s\in J$) shows that $U^{m,J}\in\Free_{j+1}$, $h_{m,J}$ is active, the replaced endpoint $E\inertto U^{m,J}$ is inert, and every remaining endpoint $D\inertto U^{m,J}$ ($s'\notin J$) is inert with monic positive-dimensional generator maps factoring through $C_d\subseteq\Gen_d(U^{m,J})$.
  \item For $|J|=2$ ($\sT,\sQ$), write $J=\{s_0,s_1\}$ and form \lk{equation.8.4}{Equation\nobreakspace 8.4\null } in two pushouts by pushout pasting.
  The first pushout along $s_0$ yields $U_1\in\Free_{j+1}$ in which the remaining endpoints $s\neq s_0$ remain inert with pairwise disjoint monomorphisms into $C_d(U_1)$ ($1\leq d\leq j$).
  The second pushout glues $U_1$ along $s_1$, whose positive-dimensional generators are disjoint from the replaced endpoint $E_{s_0}$ and (for $\sQ$) also from $s=1$.
  Applying \lk{lemma.8.6.19}{Lemma\nobreakspace 8.6.19\null }\lk{section*.973}{\textup{{\textup  {(i)}}\null }}--\lk{section*.975}{\textup{{\textup  {(iii)}}\null }} at the second pushout shows that $U^{m,J}\in\Free_{j+1}$, $h_{m,J}$ is active as a composite of active maps, both replaced endpoints $E\inertto U^{m,J}$ ($s\in J$) are inert, and for $\sQ$ the middle unchanged endpoint $D\inertto U^{\sQ}$ ($s=1$) is also inert.
\end{enumerate}

To show that $P^{m,J}$ lies in $\cG_{n,\mathrm{real}}$, recall that $\sR_{U^{m,J}}$ preserves small colimits (\lk{section*.959}{Lemma\nobreakspace 8.6.14\null \nobreakspace\textup{{\textup  {(i)}}\null }}).
Therefore we obtain the pushout decomposition
\[
  P^{m,J}
  \;\simeq\;
  \sR_{U^{m,J}}\bigl(P_m(D,M)\to G_{U^{m,J}}\bigr)
  \mathop{\amalg}_{\coprod\nolimits_{s\in J}\sR_{U^{m,J}}(M\to G_{U^{m,J}})}
  \coprod_{s\in J}\sR_{U^{m,J}}\bigl(M'\to G_{U^{m,J}}\bigr).
\]
Since $h_{m,J}$ is active and $P_m(D,M)\in\cG_{n,\mathrm{real}}$ (\lk{lemma.8.6.17}{Lemma\nobreakspace 8.6.17\null }), the first summand $Q_0=\sR_{U^{m,J}}(P_m(D,M))$ belongs to $\cG_{n,\mathrm{real}}$ (\lk{section*.963}{Lemma\nobreakspace 8.6.15\null \nobreakspace\textup{{\textup  {(ii)}}\null }}).
For each $s\in J$, the endpoint augmentation of $M$ factors as
\[
  M\longrightarrow G_D\xrightarrow{\ G_\beta\ }G_E\xrightarrow{\ G_{e_s}\ }G_{U^{m,J}}
\]
through the inert inclusion $e_s\colon E\inertto U^{m,J}$.
By \lk{section*.959}{Lemma\nobreakspace 8.6.14\null \nobreakspace\textup{{\textup  {(i)}}\null }} and \lk{section*.963}{Lemma\nobreakspace 8.6.15\null \nobreakspace\textup{{\textup  {(ii)}}\null }}, $\sR_{U^{m,J}}(M\to G_{U^{m,J}})$ is the realized presentation $L=\sR_E(M\to G_D\to G_E)\in\cG_{n,\mathrm{real}}$ postcomposed with $G_{e_s}$, and $\sR_{U^{m,J}}(M'\to G_{U^{m,J}})$ is $M'\in\cG_{n,\mathrm{real}}$ postcomposed with $G_{e_s}$.
Fix $A\in\Atom_n$ and an inert functor $k\colon\rho_n A\inertto U^{m,J}$.
By right cancellation of inert maps and contractibility of the inert atomic fibres of $L$ and $M'$ over $G_E$, both $L\to G_E\to G_{U^{m,J}}$ and $M'\to G_E\to G_{U^{m,J}}$ have fibre $\fib_k(G_E(A)\to G_{U^{m,J}}(A))$ over $k$.
Thus $L(A)\to M'(A)$ induces an equivalence $F_{s,k}\xrightarrow{\simeq}F'_{s,k}$ on fibres over $k$.
By universality of colimits in $\Spa$ \cite[{Corollary~7.7.3.23, \href{https://kerodon.net/tag/05V5}{Tag\nobreakspace 05V5}}]{Lur18},
\[
  \fib_k\bigl(P^{m,J}(A)\to G_{U^{m,J}}(A)\bigr)
  \;\simeq\;
  \fib_k\bigl(Q_0(A)\to G_{U^{m,J}}(A)\bigr)
  \mathop{\amalg}_{\coprod\nolimits_{s\in J}F_{s,k}}
  \coprod_{s\in J}F'_{s,k}
  \;\simeq\;\ast.
\]
Hence $P^{m,J}\in\cG_{n,\mathrm{real}}$.
The unit of $\sR_{U^{m,J}}$ supplies the canonical endpoint maps from $M$ ($s\notin J$) and $M'$ ($s\in J$).

\emph{Assertions~\lk{section*.979}{\textup{{\textup  {(ii)}}\null }} and~\lk{section*.980}{\textup{{\textup  {(iii)}}\null }}.}
On \lk{equation.8.4}{Equation\nobreakspace 8.4\null }, the maps $\beta\circ\overline{\pi}_{\mathrm{cyl}}\colon\overline{\Cyl}_i^{(m)}(D)\to E$ and $\id_E$ on each $s\in J$ agree along $\overline{\operatorname{end}}_m^{(s)}$ because $\overline{\pi}_{\mathrm{cyl}}\circ\overline{\operatorname{end}}_m^{(s)}\simeq\id_D$ (\lk{construction.8.2.19}{Construction\nobreakspace 8.2.19\null }).
They therefore induce the collapse $U^{m,J}\to E$.
Before reflection, the collapse $P_m(D,M)\to M\xrightarrow{v}M'$ and $\id_{M'}$ on each $s\in J$ agree over $U^{m,J}\to E$.
Since $(E,M')\in\mathsf{Aug}_{\mathrm{real}}^{\mathrm{ac}}(\Mol_n^+)$, the relative universal property of $\sR$ (\lk{section*.959}{Lemma\nobreakspace 8.6.14\null \nobreakspace\textup{{\textup  {(i)}}\null }}) extends this map uniquely to a collapse $(U^{m,J},P^{m,J})\to(E,M')$.

For $\sC=(1,\varnothing)$ put $C=U^{\sC}=\overline{\Cyl}_i^{(1)}(D)$ and $q=\overline{\pi}_{\mathrm{cyl}}\colon C\to D$.
Since $D\in\Free_i$, $i<n$ and $(D,M)\in\cG_{n,\mathrm{real}}$, \lk{lemma.8.6.17}{Lemma\nobreakspace 8.6.17\null } at $m=1$ gives a realized presentation
\[
  \pr_1\colon P_1(D,M)=G_C\mathop{\times}_{G_D}M\longrightarrow G_C.
\]
In particular $\pr_1$ is active-cartesian (\lk{section*.957}{Definition\nobreakspace 8.6.13\null \nobreakspace\textup{{\textup  {(2)}}\null }}).
The pushout in \lk{equation.8.5}{Equation\nobreakspace 8.5\null } has no endpoint replacements, so the unit $\eta\colon P_1(D,M)\to P^{\sC}$ over $G_C$ is an equivalence by full faithfulness of the inclusion in \lk{section*.959}{Lemma\nobreakspace 8.6.14\null \nobreakspace\textup{{\textup  {(i)}}\null }}.
Writing $\nu\colon M\to G_D$ for the augmentation, we have $\nu\circ\pr_2\simeq G_q\circ\pr_1$ by the pullback square.
Thus $\pr_2\circ\eta^{-1}$ over $q$ defines the collapse to $(D,M)$ by fullness in \lk{definition.8.6.13}{Definition\nobreakspace 8.6.13\null }.
For $s=0,1$ put $b_s=\overline{\operatorname{end}}_1^{(s)}$.
Since $q\circ b_s\simeq\id_D$ by \lk{section*.851}{Construction\nobreakspace 8.2.19\null \nobreakspace\textup{{\textup  {(3)}}\null }}, the endpoint map is $\eta\circ(G_{b_s}\circ\nu,\id_M)$.
Its composite with the collapse is $\id_M$ over $\id_D$.
These identities are natural by \lk{lemma.8.6.17}{Lemma\nobreakspace 8.6.17\null } and naturality of the unit.
Postcomposition with $(\beta,v)$ gives the collapse to $(E,M')$ constructed above, since precomposition with $\eta$ gives $v\circ\pr_2$ over $\beta\circ q$.

Composing with $\lambda'$ (or $\lambda$ for $\sC$) equips $P^{m,J}$ with a label in $F$; because $\lambda'\circ v\simeq\lambda$, this label restricts to $\lambda$ on unchanged endpoints and to $\lambda'$ on replaced endpoints.

The ordinal maps $d^2,d^0\colon[1]\to[2]$ send $\{1\}\mapsto\{1\}$ (for $\sU\to\sH$), $\{0\}\mapsto\{1\}$ (for $\sV\to\sH$), $\{0\}\mapsto\{0\}$ (for $\sV\to\sQ$), and $\{1\}\mapsto\{2\}$ (for $\sU\to\sQ$), while $d^1\colon[1]\to[2]$ sends $\varnothing\mapsto\varnothing\subseteq\{1\}$ (for $\sC\to\sH$) and $\{0,1\}\mapsto\{0,2\}$ (for $\sT\to\sQ$).
By \lk{lemma.8.6.17}{Lemma\nobreakspace 8.6.17\null }, these induce morphisms of the pushout spans in \lk{equation.8.4}{Equation\nobreakspace 8.4\null } and \lk{equation.8.5}{Equation\nobreakspace 8.5\null }; they act as $\id_{(E,M')}$ on matched replaced endpoints and commute with collapses to $(E,M')$ (using $v\colon M\to M'$ for $\sC\to\sH$).
Applying the global relative reflector $\sR$ (\lk{section*.959}{Lemma\nobreakspace 8.6.14\null \nobreakspace\textup{{\textup  {(i)}}\null }}) produces all morphisms of~\lk{section*.980}{\textup{{\textup  {(iii)}}\null }}.
The middle-face maps $U^{\sC}\to U^{\sH}$ and $U^{\sT}\to U^{\sQ}$ are active by left cancellation against $h_{1,\varnothing}$ and $h_{1,\{0,1\}}$ because $\overline{\operatorname{mid}}_i$ is active (\lk{section*.864}{Proposition\nobreakspace 8.2.26\null \nobreakspace\textup{{\textup  {(iii)}}\null }}).

\emph{Assertion~\lk{section*.981}{\textup{{\textup  {(iv)}}\null }}.}
Pushouts in $\Catn{i+1}$ and in $\mathsf{Aug}_{\mathrm{real}}(\Mol_n^+)$, pullback presentations (\lk{lemma.8.6.17}{Lemma\nobreakspace 8.6.17\null }), and the global relative reflector $\sR$ (\lk{section*.959}{Lemma\nobreakspace 8.6.14\null \nobreakspace\textup{{\textup  {(i)}}\null }}) are functorial on arbitrary morphisms of spans.
This establishes the first claim.
Now let $(u,w)\colon(\beta_1\colon D_1\actto E_1)\to(\beta_2\colon D_2\actto E_2)$ have both $u$ and $w$ inert.
By \lk{section*.858}{Lemma\nobreakspace 8.2.25\null \nobreakspace\textup{{\textup  {(i)}}\null }}, the map $\overline{\Cyl}_i^{(m)}(u)$ is inert.
It preserves the vertex index $s$ on the copies of $\Gen_d(D_1)$ for $1\leq d\leq i$ and the interval index $r$ on the copies of $\Gen_{d-1}(D_1)$ for $2\leq d\leq i+1$.
\begin{enumerate}[label=\textup{(\arabic*)}]
  \item For $J=\varnothing$ ($\sC$), $U^{\sC}(u)=\overline{\Cyl}_i^{(1)}(u)$ is inert.
  \item For $|J|=1$ ($\sU,\sV,\sH$), \lk{section*.976}{Lemma\nobreakspace 8.6.19\null \nobreakspace\textup{{\textup  {(iv)}}\null }} applied once shows that $U^{m,J}(\beta_1)\to U^{m,J}(\beta_2)$ is inert and maps every remaining vertex-copy and cylinder summand of $U^{m,J}(\beta_1)$ into the corresponding summand of $U^{m,J}(\beta_2)$.
  \item For $|J|=2$ ($\sT,\sQ$), applying \lk{section*.976}{Lemma\nobreakspace 8.6.19\null \nobreakspace\textup{{\textup  {(iv)}}\null }} at the first pushout yields an inert functor $U_1(\beta_1)\inertto U_1(\beta_2)$ preserving the complementary summand of the second endpoint $s_1$, and applying \lk{section*.976}{Lemma\nobreakspace 8.6.19\null \nobreakspace\textup{{\textup  {(iv)}}\null }} at the second pushout shows that $U^{m,J}(\beta_1)\to U^{m,J}(\beta_2)$ is inert in $\Free_{i+1}$.\qedhere
\end{enumerate}
\end{proof}

To cancel lower-dimensional arrows inside ambient configurations, we extend the cancellation functor $\Gamma_m=\overline{\operatorname{Cancel}}_m\colon\Free_m\to\Free_{m+1}$ of \lk{proposition.8.6.8}{Proposition\nobreakspace 8.6.8\null } to realized presentations.

\begin{lemma}[Cancellation of realized presentations]
\label{lem:amb-presentation-cancellation}
Let $1\leq m<n$ and write $\Gamma_m=\overline{\operatorname{Cancel}}_m\colon\Free_m\to\Free_{m+1}$ with its natural inert inclusions $\overline{j}_+,\overline{j}_-$ (\lk{proposition.8.6.8}{Proposition\nobreakspace 8.6.8\null }).
\begin{enumerate}[label=\textup{(\roman*)}]
  \item\ilb{item:amb-presentation-cancellation-functor}
  For every $(A,P)\in\cG_{n,\mathrm{real}}$ with $A\in\Free_m$, the presheaf
  \[
    \Gamma_m P=(J_{m+1}^n)_!(\operatorname{Cancel}_m)_!(J_m^n)^*P
  \]
  (\lk{construction.8.6.10}{Construction\nobreakspace 8.6.10\null }, \lk{definition.8.6.12}{Definition\nobreakspace 8.6.12\null }) admits a canonical augmentation $\Gamma_m P\to G_{\Gamma_m A}$ placing $(\Gamma_m A,\Gamma_m P)$ in $\cG_{n,\mathrm{real}}$, functorially on arbitrary morphisms of such pairs $(A,P)$, together with a natural morphism $(A,P)\to(\Gamma_m A,\Gamma_m P)$ covering $\overline{j}_{+,A}$.
  \item\ilb{item:amb-presentation-cancellation-collapse}
  For every morphism $(A,P)\to(B,V)$ in $\cG_{n,\mathrm{real}}$ with $A\in\Free_m$ and $B\in\Free_{m-1}$, there is a natural induced morphism $(\Gamma_m A,\Gamma_m P)\to(B,V)$ whose restriction along $(A,P)\to(\Gamma_m A,\Gamma_m P)$ is the given morphism.
\end{enumerate}
\end{lemma}
\begin{proof}[prf:amb-presentation-cancellation]
\emph{Assertion~\lk{section*.983}{\textup{{\textup  {(i)}}\null }}.}
Set $K=J_{m+1}^n\circ\operatorname{Cancel}_m\colon\Mol_m^+\to\Mol_n^+$.
By \lk{construction.8.6.10}{Construction\nobreakspace 8.6.10\null } and \lk{section*.878}{Proposition\nobreakspace 8.2.36\null \nobreakspace\textup{{\textup  {(ii)}}\null }}, we have $\rho_n\circ K\simeq\iota_{m+1,n}\circ\Gamma_m\circ\rho_m$.
Because $\Free_m\hookrightarrow\Catn{m}$ is full, the action of $\Gamma_m\colon\Free_m\to\Free_{m+1}$ on mapping spaces defines a natural map
\[
  (J_m^n)^*G_A
  =\Map_{\Free_m}\bigl(\rho_m(-),A\bigr)
  \longrightarrow
  \Map_{\Free_{m+1}}\bigl(\Gamma_m(\rho_m(-)),\Gamma_m A\bigr)
  \simeq K^*G_{\Gamma_m A},
\]
functorial on all morphisms $A\to A'$ in $\Free_m$.
Composing $(J_m^n)^*P\to(J_m^n)^*G_A$ with this map and transposing across $K_!\dashv K^*$ yields the functorial augmentation $\Gamma_m P=K_!(J_m^n)^*P\to G_{\Gamma_m A}$.
The natural inert transformation $j_+\colon J_m^{m+1}\Rightarrow\operatorname{Cancel}_m$ (\lk{corollary.8.6.11}{Corollary\nobreakspace 8.6.11\null }) induces $(J_m^n)_!(J_m^n)^*P\to\Gamma_m P$.
Precomposing with the inverse of the equivalence $(J_m^n)_!(J_m^n)^*P\xrightarrow{\simeq}P$ (\lk{section*.965}{Lemma\nobreakspace 8.6.15\null \nobreakspace\textup{{\textup  {(iv)}}\null }}) produces the natural morphism $(A,P)\to(\Gamma_m A,\Gamma_m P)$ over $\overline{j}_{+,A}$.

Write $P\simeq\colim_{z\in I}\yo A_z$ over $G_A$ with inert augmentations $u_z\colon\rho_n A_z\inertto A$ and $\colim_z\Gen(A_z)\xrightarrow{\simeq}\Gen(A)$ (\lk{section*.960}{Lemma\nobreakspace 8.6.14\null \nobreakspace\textup{{\textup  {(ii)}}\null }}).
By \lk{section*.965}{Lemma\nobreakspace 8.6.15\null \nobreakspace\textup{{\textup  {(iv)}}\null }}, each $A_z$ has the form $J_m^n\widetilde A_z$ ($\widetilde A_z\in\Mol_m^+$) with $\tilde u_z\colon\rho_m\widetilde A_z\inertto A$.
Since both $(J_m^n)^*$ and $K_!$ preserve small colimits and $(J_m^n)^*(\yo J_m^n\widetilde A_z)\simeq \yo\widetilde A_z$ (\lk{section*.877}{Proposition\nobreakspace 8.2.36\null \nobreakspace\textup{{\textup  {(i)}}\null }}), we obtain the presentation
\[
  \Gamma_m P\;\simeq\;\colim_{z\in I}\yo\bigl(J_{m+1}^n\operatorname{Cancel}_m(\widetilde A_z)\bigr)
  \qquad\textnormal{over }G_{\Gamma_m A},
\]
where the augmentation of the $z$-th summand is $\Gamma_m(\tilde u_z)\colon\Gamma_m(\rho_m\widetilde A_z)\inertto\Gamma_m A$, which is inert by \lk{section*.951}{Proposition\nobreakspace 8.6.8\null \nobreakspace\textup{{\textup  {(i)}}\null }}.
Because $\Gamma_m$ preserves computad colimits (\lk{section*.951}{Proposition\nobreakspace 8.6.8\null \nobreakspace\textup{{\textup  {(i)}}\null }}), we have
\[
\colim_z\Gen(\operatorname{Cancel}_m\widetilde A_z)\simeq\Gamma_m(\colim_z\Gen(\widetilde A_z))\xrightarrow{\simeq}\Gen(\Gamma_m A).
\]
By \lk{section*.960}{Lemma\nobreakspace 8.6.14\null \nobreakspace\textup{{\textup  {(ii)}}\null }}, $(\Gamma_m A,\Gamma_m P)$ belongs to $\cG_{n,\mathrm{real}}$.

\emph{Assertion~\lk{section*.984}{\textup{{\textup  {(ii)}}\null }}.}
Let $(A,P)\to(B,V)$ have $B\in\Free_{m-1}$.
By~\lk{section*.983}{\textup{{\textup  {(i)}}\null }}, this induces $(\Gamma_m A,\Gamma_m P)\to(\Gamma_m B,\Gamma_m V)$ naturally under $(A,P)\to(B,V)$.
By \lk{section*.953}{Proposition\nobreakspace 8.6.8\null \nobreakspace\textup{{\textup  {(iii)}}\null }}, $\overline{j}_{+,B}\colon B\xrightarrow{\simeq}\Gamma_m B$ is a natural equivalence.
Moreover, by \lk{section*.965}{Lemma\nobreakspace 8.6.15\null \nobreakspace\textup{{\textup  {(iv)}}\null }} at $m-1$, we have $(J_{m-1}^n)_!(J_{m-1}^n)^*V\xrightarrow{\simeq}V$, and by \lk{corollary.8.6.11}{Corollary\nobreakspace 8.6.11\null }, $j_+|_{J_{m-1}^m}\colon J_{m-1}^{m+1}\xrightarrow{\simeq}\operatorname{Cancel}_m\circ J_{m-1}^m$ is a natural equivalence.
Hence $(B,V)\to(\Gamma_m B,\Gamma_m V)$ is a natural equivalence in $\cG_{n,\mathrm{real}}$.
Write $\eta$ for this positive inclusion and $f$ for the given morphism $(A,P)\to(B,V)$.
The desired collapse is $\eta_{(B,V)}^{-1}\circ\Gamma_m(f)\colon(\Gamma_m A,\Gamma_m P)\to(B,V)$.
By naturality, $\eta_{(B,V)}^{-1}\circ\Gamma_m(f)\circ\eta_{(A,P)}\simeq f$.
The construction is natural since $\eta$ restricts to a natural equivalence on the targets in $\Free_{m-1}$.
\end{proof}

\begin{convention}[Implicit identity extensions]
\label{conv:actnec-implicit-identity-extension}
In formulas combining molecules of dimension $j$ with molecules of a higher ambient dimension $k>j$, a molecule of dimension $j$ denotes its identity extension along $J_j^k\colon\Mol_j^+\hookrightarrow\Mol_k^+$ (\lk{definition.8.2.38}{Definition\nobreakspace 8.2.38\null }), and a presheaf $W$ on $\Mol_j^+$ denotes $(J_j^k)_!W$, its left Kan extension along $(J_j^k)^{\op}$.
\end{convention}

\section{Globe probes and the cell-limit formula}\label{sec:actnec-globe-probes}

We choose simultaneously closed small families of presentations (\lk{lemma.8.7.1}{Lemma\nobreakspace 8.7.1\null }) and compare ordinary and ambient globe probes (\lk{proposition.8.7.14}{Proposition\nobreakspace 8.7.14\null }).
The boundary functors of globe probes are realization fibrations (\lk{theorem.8.7.36}{Theorem\nobreakspace 8.7.36\null }).
Groupoid completion then gives the skeletal cell-limit formula for $1$-discrete molecules and the Segal condition on globular sums (\lk{theorem.8.7.45}{Theorem\nobreakspace 8.7.45\null }).

\begin{lemma}[Simultaneously closed essentially small families exist]
\label{lem:amb-small-closed-families}
Fix $n\geq0$.
There exist essentially small full subcategories
\[
  \cG_k^0\hookrightarrow\cG_k,\qquad
  \cF_k^0\hookrightarrow\Free_k\quad(0\leq k\leq n),\qquad
  \cG_{\mathrm{real}}^0\hookrightarrow\cG_{n,\mathrm{real}}
\]
with the following properties.
\begin{enumerate}[label=\textup{(\roman*)}]
  \item\ilb{item:amb-small-closed-families-ordinary}
  Each $\cG_k^0$ contains $\cN_k$ and is closed under inert pullback, active-image transport, cell reversals and gluing along finite-poset inert cocones $(B_z\inertto B)_z$ in $\Mol_k^+$ for which $\colim_z\Gen(B_z)\to\Gen(B)$ is an equivalence.
  For $k\geq1$ it contains $(J_{k-1}^k)_!\cG_{k-1}^0$.
  Each $\cF_k^0$ contains $\rho_k(\Mol_k^+)$, and $\cF_k^0=\cF_n^0\cap\Free_k$ under dimension inclusion.
  In particular the $\cF_k^0$ are nested.
  Every $(B,W)\in\cG_{\mathrm{real}}^0$ has $B\in\cF_n^0$.
  \item\ilb{item:amb-small-closed-families-bridge}
  For every $(W\to\yo P)\in\cG_n^0$, the composite $(\rho_n P,W\to G_{\rho_n P})$ lies in $\cG_{\mathrm{real}}^0$.
  Conversely, for every $(B,W)\in\cG_{\mathrm{real}}^0$, $P\in\Mol_n^+$ and inert functor $j\colon\rho_n P\inertto B$, the support pullback $W\times_{G_B}\yo P\to\yo P$ lies in $\cG_n^0$.
  \item\ilb{item:amb-small-closed-families-ambient}
  The following operations on pairs in $\cG_{\mathrm{real}}^0$ take values in $\cG_{\mathrm{real}}^0$.
  \begin{enumerate}[label=\textup{(\alph*)}]
    \item\ilb{item:amb-small-closed-families-cylinders}
    For $0\leq j<n$, $D\in\cF_j^0$ and $m\in\{0,1,2\}$, take the reduced-cylinder pullback $(\overline{\Cyl}_j^{(m)}(D),P_m(D,M))$ of $(D,M)$, with target in $\cF_{j+1}^0$.
    \item\ilb{item:amb-small-closed-families-strips}
    For $1\leq i<n$ and $0\leq j\leq i$, take the six endpoint strips $(U^{m,J},P^{m,J})$ of \lk{construction.8.6.20}{Construction\nobreakspace 8.6.20\null } for a morphism $(D,M)\to(E,M')$ over an active functor in $\Free_i$ with $D,E\in\cF_j^0$.
    Their targets lie in $\cF_{j+1}^0$.
    \item\ilb{item:amb-small-closed-families-cancel}
    For $1\leq m<n$ and $A\in\cF_m^0$, take the cancellation $(\Gamma_m A,\Gamma_m P)$ of $(A,P)$, with target in $\cF_{m+1}^0$.
    \item\ilb{item:amb-small-closed-families-gluing}
    Take realized pullbacks along inert maps in $\cF_k^0$ for $0\leq k\leq n$, and active-image reflections $\sR_{B'}$ along active maps $B\actto B'$ in $\cF_n^0$.
    For every finite poset $K$ and every diagram of pairs $(B_z,W_z)_{z\in K}$ with inert target transitions, take the gluing
    \[
      (B,W)=\Bigl(\colim_{z\in K} B_z,\ \colim_{z\in K} W_z\Bigr).
    \]
    The target colimit in $\Catn{n}$ has inert legs and is the realization of the computad colimit.
    For every $0\leq k\leq n$,
    \[
      B\in\cF_k^0
      \quad\Longleftrightarrow\quad
      B_z\in\cF_k^0\ \text{for all }z\in K,
    \]
    and in this case the target colimit can be computed in $\Catn{k}$.

    In particular this applies to spans and to $I_k$-diagrams $(\rho_n S_{j,\epsilon},W_{S,j,\epsilon})$ of realized composites with inert target transitions.
    For such an $I_k$-diagram the boundary gluing $(S_\partial,W_{S,\partial})$ has $S_\partial\in\cF_k^0$ if and only if all $\rho_n S_{j,\epsilon}$ belong to $\cF_k^0$.
    Active marks $J_j^n c_j\actto S_{j,\epsilon}$ suffice, as in $V_k^{\mathrm{real}}(b)$ of \lk{definition.8.7.13}{Definition\nobreakspace 8.7.13\null }.
    \item\ilb{item:amb-small-closed-families-truncation}
    For $A\in\cF_k^0$, take the truncations $(A_{\leq i},P\times_{G_A}G_{A_{\leq i}})$ of $(A,P)$, with target in $\cF_i^0$ for $0\leq i\leq k$, and for $k\geq1$ take the reversal $(A^{\opd{k}},P^{\opd{k}})$, with target in $\cF_k^0$.
  \end{enumerate}
\end{enumerate}
\end{lemma}
\begin{proof}[prf:amb-small-closed-families]
\emph{Step~1: the ordinary operations.}
For ordinary presentations, inert pullback and gluing are covered by \lk{lemma.8.3.21}{Lemma\nobreakspace 8.3.21\null }, since the cocones in the statement are small and induce computad colimits.
Transport along an active map and reversal in a subset of the $k$ dimensions preserve generalized presentations by \lk{section*.909}{Lemma\nobreakspace 8.3.23\null \nobreakspace\textup{{\textup  {(ii)}}\null }} and \lk{section*.933}{Lemma\nobreakspace 8.5.8\null \nobreakspace\textup{{\textup  {(iii)}}\null }}.

For $1\leq k\leq n$ put $J=J_{k-1}^k$ (\lk{definition.8.2.38}{Definition\nobreakspace 8.2.38\null }).
Let $(W\to\yo B)\in\cG_{k-1}$.
By \lk{lemma.8.3.18}{Lemma\nobreakspace 8.3.18\null }, $W\simeq\colim_z\yo E_z$ over $\yo B$ for a small diagram of inert morphisms $E_z\inertto B$.
Left Kan extension preserves colimits and sends representables to representables, by the equivalences
\[
  \Map(J_!\yo E,X)\simeq\Map(\yo E,J^*X)\simeq X(JE).
\]
By naturality in $E$, we obtain $J_!W\simeq\colim_z\yo(JE_z)$ over $\yo(JB)$, again indexed by a diagram of inert morphisms by \lk{section*.879}{Proposition\nobreakspace 8.2.36\null \nobreakspace\textup{{\textup  {(iii)}}\null }}.
The converse in \lk{lemma.8.3.18}{Lemma\nobreakspace 8.3.18\null } shows that $J_!W\to\yo(JB)$ is active-cartesian.
By \lk{proposition.7.2.38}{Proposition\nobreakspace 7.2.38\null } and \lk{section*.880}{Proposition\nobreakspace 8.2.36\null \nobreakspace\textup{{\textup  {(iv)}}\null }}, every inert atomic occurrence in $JB$ is equivalent to $Ja$ for an inert atomic occurrence $a\colon A\inertto B$.
The unit $W\to J^*J_!W$ is an equivalence on representables by \lk{section*.877}{Proposition\nobreakspace 8.2.36\null \nobreakspace\textup{{\textup  {(i)}}\null }}, hence on $W$, since restriction preserves pointwise colimits.
Naturality of the unit for $W\to\yo B$ therefore gives
\[
  \fib_{Ja}\bigl((J_!W)(JA)\to\yo(JB)(JA)\bigr)
  \simeq \fib_a\bigl(W(A)\to\yo B(A)\bigr)
  \simeq\ast .
\]
Hence $J_!W\to\yo(JB)$ belongs to $\cG_k$ (\lk{definition.8.3.16}{Definition\nobreakspace 8.3.16\null }).

\emph{Step~2: the realized operations.}
The two comparisons in~\lk{section*.987}{\textup{{\textup  {(ii)}}\null }} are \lk{section*.964}{Lemma\nobreakspace 8.6.15\null \nobreakspace\textup{{\textup  {(iii)}}\null }}, with $j$ inert in the pullback direction.
For $(D,M)\in\cG_{n,\mathrm{real}}$ with $D\in\Free_j$ and $j<n$, \lk{lemma.8.6.17}{Lemma\nobreakspace 8.6.17\null } gives the realized cylinder presentation for each indicated $m$.
Its target belongs to $\Free_{j+1}$ by \lk{section*.858}{Lemma\nobreakspace 8.2.25\null \nobreakspace\textup{{\textup  {(i)}}\null }} for $j\geq1$ and is $D$ for $j=0$ by \lk{convention.8.6.16}{Convention\nobreakspace 8.6.16\null }.
For the strips, give the morphism over the active map in $\Free_i$ its unique label in the terminal presheaf.
The target pushout and the reflected presentation in \lk{construction.8.6.20}{Construction\nobreakspace 8.6.20\null } do not depend on the labels.
Since $1\leq i<n$ and $D,E\in\Free_j$ with $j\leq i$, \lk{section*.978}{Proposition\nobreakspace 8.6.21\null \nobreakspace\textup{{\textup  {(i)}}\null }} gives all six realized pairs with targets in $\Free_{j+1}$.
For $A\in\Free_m$ and $1\leq m<n$, \lk{section*.983}{Lemma\nobreakspace 8.6.22\null \nobreakspace\textup{{\textup  {(i)}}\null }} gives the realized cancellation with target in $\Free_{m+1}$.

We identify $\Free_k$ with its full essential image in $\Free_n$ by \lk{section*.54}{Proposition\nobreakspace 1.1.24\null \nobreakspace\textup{{\textup  {(i)}}\null }} and \lk{lemma.2.1.7}{Lemma\nobreakspace 2.1.7\null }.
By \lk{theorem.2.6.2}{Theorem\nobreakspace 2.6.2\null } the inert subcategory identifies with $\Cpd_k$, and the inclusion with extension of computads.
Since extension of computads is fully faithful, the inert maps between these objects are the same in either dimension.
For $A\in\Free_k$ and $0\leq i\leq k$, \lk{corollary.2.4.1}{Corollary\nobreakspace 2.4.1\null } identifies $A_{\leq i}$ with a free $i$-category and the counit with a computad map, which realizes to an inert functor.
The pullback along this counit and the pullbacks along the other specified inert maps preserve realized presentations by \lk{section*.962}{Lemma\nobreakspace 8.6.15\null \nobreakspace\textup{{\textup  {(i)}}\null }}.
For $1\leq k\leq n$, the reversal of a pair over $A$ is realized by \lk{section*.966}{Lemma\nobreakspace 8.6.15\null \nobreakspace\textup{{\textup  {(v)}}\null }}, and $A^{\opd{k}}\in\Free_k$ by \lk{section*.358}{Proposition\nobreakspace 4.2.2\null \nobreakspace\textup{{\textup  {(ii)}}\null }}.
For an active functor $B\actto B'$ in $\Free_n$, \lk{section*.963}{Lemma\nobreakspace 8.6.15\null \nobreakspace\textup{{\textup  {(ii)}}\null }} gives the required reflection.

\emph{Step~3: gluing and dimension.}
Let $K$ be a finite poset and let $(B_z,W_z)_{z\in K}$ be a diagram of realized presentations with inert target transitions.
The target diagram lifts to computads by \lk{theorem.2.6.2}{Theorem\nobreakspace 2.6.2\null }.
By \lk{lemma.2.1.7}{Lemma\nobreakspace 2.1.7\null } the free functor takes their colimit to the $\Catn{n}$-colimit $B$, so the legs are inert and $\colim_z\Gen(B_z)\to\Gen(B)$ is an equivalence.
This verifies the hypotheses of \lk{section*.962}{Lemma\nobreakspace 8.6.15\null \nobreakspace\textup{{\textup  {(i)}}\null }} for the induced augmentation
\[
  \colim_z W_z\longrightarrow\colim_z G_{B_z}\longrightarrow G_B .
\]
For $0\leq k\leq n$, a free category belongs to $\Free_k$ exactly when its generators above dimension $k$ are empty, by \lk{notation.2.1.4}{Notation\nobreakspace 2.1.4\null }, the recursive description in \lk{definition.2.1.2}{Definition\nobreakspace 2.1.2\null }, and uniqueness of the computad in \lk{theorem.2.6.2}{Theorem\nobreakspace 2.6.2\null }.
Since $\Gen_d(B)\simeq\colim_z\Gen_d(B_z)$ by \lk{lemma.2.1.7}{Lemma\nobreakspace 2.1.7\null }, this condition holds for $B$ exactly when it holds for every $B_z$.
Indeed each vertex space maps to the colimit, and a colimit of empty spaces is empty, also for $K=\varnothing$.
When the condition holds, the lifted diagram lies in $\Cpd_k$, and extension preserves its colimit by the adjunction of \lk{lemma.2.1.7}{Lemma\nobreakspace 2.1.7\null }.
Realizing there computes the same colimit in dimension $k$.

\emph{Step~4: smallness of the ambient categories.}
Each $\Mol_k^+$ is essentially small.
In positive dimension its objects form the core of $\Mol(c_k)$, which is essentially small by \lk{lemma.2.1.9}{Lemma\nobreakspace 2.1.9\null } and \lk{corollary.3.1.17}{Corollary\nobreakspace 3.1.17\null }.
The spaces of active and of inert arrows are essentially small by \lk{theorem.7.1.41}{Theorem\nobreakspace 7.1.41\null } and \lk{lemma.8.2.4}{Lemma\nobreakspace 8.2.4\null }.
The space of all arrows is equivalent to that of composable active--inert pairs, since factorizations are contractible.
For $k=0$ use \lk{convention.7.1.47}{Convention\nobreakspace 7.1.47\null }.
The presheaf categories on these categories and $\Catn{k}$ are locally small, since natural transformation spaces are small limits of mapping spaces of small spaces, using \lk{convention.1.1.16}{Convention\nobreakspace 1.1.16\null } for $\Catn{k}$.
So are the two categories of augmentations in \lk{construction.8.3.1}{Construction\nobreakspace 8.3.1\null } and \lk{definition.8.6.13}{Definition\nobreakspace 8.6.13\null }, whose mapping spaces are pullbacks of small mapping spaces.

\emph{Step~5: the closure.}
Start with $\cG_{k,0}=\cN_k$ and let $\cG_{\mathrm{real},0}$ be spanned by the realized composites of the objects of $\cG_{n,0}$.
By \lk{definition.8.3.4}{Definition\nobreakspace 8.3.4\null } the first list is indexed by objects and active arrows of $\Mol_k^+$.
Identity augmentations have cartesian naturality squares, since the vertical maps are identities, and contractible fibres.
The necklaces are generalized presentations by \lk{corollary.8.3.20}{Corollary\nobreakspace 8.3.20\null }.
Hence both lists give essentially small full subcategories of the required ambient categories.
For every $s\geq0$, let $\cF_{n,s}$ be the full subcategory spanned by the targets of $\cG_{\mathrm{real},s}$, and put $\cF_{k,s}=\cF_{n,s}\cap\Free_k$.
For every $P\in\Mol_k^+$, the object $\rho_k P$ belongs to $\cF_{k,0}$.
Indeed, the realized identity presentation of $J_k^n P$ has target $\rho_k P$ under dimension inclusion by \lk{section*.878}{Proposition\nobreakspace 8.2.36\null \nobreakspace\textup{{\textup  {(ii)}}\null }}, iterated $n-k$ times.

To pass from $s$ to $s+1$, retain the ordinary and realized presentations and adjoin all outputs of the operations of Steps~1--3 on data of index $s$, taking full subcategories closed under equivalence.
Use all molecules as auxiliary inputs in the ordinary operations and in support pullbacks.
Use free targets of index $s$ as the additional sources of inert functors and targets of active functors in the realized operations.
Take the target families again by the same prescription.
Thus every new pair contributes its target in every dimension to which it belongs.

Suppose the categories of index $s$ are essentially small.
After choosing small representatives, diagrams of each fixed finite shape in these categories form an essentially small functor category.
Additional maps, such as $\rho_n P\inertto B$ in the support pullback, range over small mapping spaces with both ends prescribed.
Compatibility data are also small, being fibres of maps of diagram spaces with these fixed vertices.
The inert, active and colimit conditions restrict the choices, and the strips require no choice of an auxiliary presheaf.
There are only countably many finite posets up to isomorphism.
All the constructions respect equivalences of inputs, so their outputs again have small lists of representatives.
By Step~4, the categories of index $s+1$ are essentially small.

Take the increasing unions over $s\geq0$ in each category.
They are full and essentially small, by the countable union of the lists of representatives (\lk{convention.1.1.1}{Convention\nobreakspace 1.1.1\null }).
Every input has only finitely many vertices to place in the families, so it belongs to the categories of one common index $s$ by fullness, and its output belongs to those of index $s+1$.
The target prescription gives $\cF_k^0=\cF_n^0\cap\Free_k$, so the dimension criterion of Step~3 gives the asserted membership criterion.

Finally, an active mark $J_j^n c_j\actto S_{j,\epsilon}$ realizes to an active functor $c_j\actto\rho_n S_{j,\epsilon}$ by \lk{section*.878}{Proposition\nobreakspace 8.2.36\null \nobreakspace\textup{{\textup  {(ii)}}\null }} and \lk{lemma.8.1.9}{Lemma\nobreakspace 8.1.9\null }.
By \lk{lemma.3.1.9}{Lemma\nobreakspace 3.1.9\null } it is the extension of an object of $\Mol(c_j)=\Mol_j$ in dimension $j$.
Thus $\rho_n S_{j,\epsilon}$ is equivalent to $\rho_j P$ for some $P\in\Mol_j^+$, by \lk{construction.7.1.44}{Construction\nobreakspace 7.1.44\null } in positive dimension and \lk{convention.7.1.47}{Convention\nobreakspace 7.1.47\null } in dimension zero.
Hence $\rho_n S_{j,\epsilon}\in\cF_j^0$, and $\cF_j^0\hookrightarrow\cF_k^0$ since $j<k$.
For $I_0=\varnothing$ the empty gluing above applies.
\end{proof}

\begin{convention}[Fixed essentially small families]
\label{conv:amb-small-families}
Fix a triple $(\{\cG_k^0\},\{\cF_k^0\},\cG_{\mathrm{real}}^0)$ of simultaneously closed essentially small families supplied by \lk{lemma.8.7.1}{Lemma\nobreakspace 8.7.1\null }, each closed under equivalence.
Use $\{\cG_k^0\}$ to form labelled presentations and ordinary probes, and $\cG_{\mathrm{real}}^0$ to form realized labelled presentations.
For $T\in\Mol_n^+$, abbreviate $\cJ_{\cG}(T):=\cJ_{\cG_n^0}(T)$ and $\cJ_{\cG}^{\Act}(T):=\cJ_{\cG_n^0}^{\Act}(T)$ (\lk{definition.8.3.17}{Definition\nobreakspace 8.3.17\null }).
\end{convention}

\begin{definition}[Presentations labelled in a presheaf]
\label{def:actnec-labelled-presentations}
With the closed family $\{\cG_k^0\}_{0\leq k\leq n}$ of \lk{convention.8.7.2}{Convention\nobreakspace 8.7.2\null }, set $\cC=\Mol_n^+$ and let $F\in\PSh(\cC)$.
The $\infty$-category $\mathcal A_F$ of \emph{generalized presentations labelled in $F$} is the full subcategory of
\[
  \mathsf{Aug}(\cC)\mathop{\times}_{\PSh(\cC)}\PSh(\cC)_{/F}
\]
spanned by diagrams $F\leftarrow W\xrightarrow{\nu}\yo B$ with $(W\to \yo B)\in\cG_n^0$ (\lk{construction.8.3.1}{Construction\nobreakspace 8.3.1\null }).
Write $u\colon\mathcal A_F\to\cC$ for the target projection sending $(F\leftarrow W\to \yo B)$ to $B$.
\end{definition}

\begin{notation}[Globular boundary poset]
\label{not:actnec-globular-boundary-poset}
For $0\leq k\leq n$, let $I_k$ be the finite poset with objects
\[
  (j,\epsilon)\qquad(0\leq j<k,\ \epsilon\in\{-,+\}),
\]
with $(j,\epsilon)<(l,\delta)$ if and only if $j<l$.
Let $g_k\colon I_k\to\Mol_n^+$ be the diagram $(j,\epsilon)\mapsto J_j^nc_j$ with the standard inert globe-face maps (\lk{definition.8.2.38}{Definition\nobreakspace 8.2.38\null }).
\end{notation}

\begin{definition}[Boundary diagrams and unrefined active globe probes]
\label{def:actnec-boundary-diagrams}
Let $0\leq k\leq n$, let $F\in\PSh(\cC)$ for $\cC=\Mol_n^+$, and use $\cJ_{\cG}^{\Act}(J_k^nc_k)$ (\lk{convention.8.7.2}{Convention\nobreakspace 8.7.2\null }), $u\colon\mathcal A_F\to\cC$ (\lk{definition.8.7.3}{Definition\nobreakspace 8.7.3\null }), and $g_k\colon I_k\to\cC$ (\lk{notation.8.7.4}{Notation\nobreakspace 8.7.4\null }).
\begin{enumerate}[label=\textup{(\arabic*)}]
  \item\ilb{item:actnec-boundary-diagrams-dk}
  Define $\mathcal D_k(F)$ to be the full subcategory of
  \[
    \Fun(I_k,\mathcal A_F)\mathop{\times}_{\Fun(I_k,\cC)}\Fun(I_k,\cC)_{g_k/}
  \]
  spanned by diagrams whose marking $g_k\to u\circ D$ is objectwise active.
  Write $\mathcal D_k^{\Inert}(F)\hookrightarrow\mathcal D_k(F)$ for the full subcategory of those diagrams $D$ for which $u\circ D$ sends every arrow of $I_k$ to an inert arrow.
  \item\ilb{item:actnec-boundary-diagrams-kk}
  Define $\mathcal K_k(F)$ to be the right fibration over $\cJ_{\cG}^{\Act}(J_k^nc_k)$ classified by $\Map(-,F)$.
\end{enumerate}
\end{definition}

\begin{construction}[Boundary restriction of unrefined globe probes]
\label{con:actnec-boundary-restriction}
Let $0\leq k\leq n$ and $F\in\PSh(\cC)$, with $\mathcal K_k(F)$ as in \lk{definition.8.7.5}{Definition\nobreakspace 8.7.5\null } and implicit identity extensions (\lk{convention.8.6.23}{Convention\nobreakspace 8.6.23\null }, suppressing $J_j^n$ on faces).
Evaluating the signed face diagram of \lk{definition.3.1.10}{Definition\nobreakspace 3.1.10\null } and applying active--inert factorization (\lk{lemma.1.3.3}{Lemma\nobreakspace 1.3.3\null }) defines a functor $\cJ_{\cG}^{\Act}(J_k^nc_k)\to\Fun(I_k,\cC)_{g_k/}$ sending $(J_k^nc_k\actto B,W\to \yo B)$ to the diagram of active face markings $J_j^nc_j\actto\partial_j^\epsilon B$ with inert face inclusions $\partial_j^\epsilon B\inertto B$.
Pulling back $W\to \yo B$ along $\yo\partial_j^\epsilon B\to \yo B$ and composing the label $W\to F$ with the projection $W\times_{\yo B}\yo\partial_j^\epsilon B\to W$ defines the \emph{boundary-restriction functor}
\[
  \operatorname{Bd}_k\colon\mathcal K_k(F)\longrightarrow
  \Fun\Bigl(I_k,\mathsf{Aug}(\cC)\mathop{\times}_{\PSh(\cC)}\PSh(\cC)_{/F}\Bigr)
  \mathop{\times}_{\Fun(I_k,\cC)}\Fun(I_k,\cC)_{g_k/},
\]
whose value at $q=(J_k^nc_k\actto B,\,W\to \yo B,\,W\to F)$ sends $(j,\epsilon)\in I_k$ to
\[
  \operatorname{Bd}_k(q)_{j,\epsilon}
  =\bigl(F\longleftarrow W\mathop{\times}_{\yo B}\yo\partial_j^\epsilon B\longrightarrow \yo\partial_j^\epsilon B\bigr).
\]
\end{construction}

\begin{lemma}[{Boundary restrictions land in $\mathcal D_k^{\Inert}(F)$}]
\label{lem:actnec-boundary-restriction-small}
For every $0\leq k\leq n$, the functor $\operatorname{Bd}_k$ of \lk{construction.8.7.6}{Construction\nobreakspace 8.7.6\null } factors through the full subcategory $\mathcal D_k^{\Inert}(F)$ (\lk{definition.8.7.5}{Definition\nobreakspace 8.7.5\null }).
\end{lemma}
\begin{proof}[prf:actnec-boundary-restriction-small]
For every $q=(J_k^nc_k\actto B,\,W\to \yo B,\,W\to F)\in\mathcal K_k(F)$ and every $(j,\epsilon)\in I_k$, the face inclusion $\partial_j^\epsilon B\inertto B$ is inert.
Hence $W\times_{\yo B}\yo\partial_j^\epsilon B\to \yo\partial_j^\epsilon B$ is a generalized presentation (\lk{section*.905}{Lemma\nobreakspace 8.3.21\null \nobreakspace\textup{{\textup  {(i)}}\null }}) belonging to $\cG_n^0$ (\lk{convention.8.7.2}{Convention\nobreakspace 8.7.2\null }), and the marking $g_k(j,\epsilon)=J_j^nc_j\actto\partial_j^\epsilon B$ is active.
Every transition $\partial_j^\epsilon B\to\partial_l^\delta B$ is a map over $B$ between inert arrows, so it is inert by right cancellation (\lk{proposition.1.2.2}{Proposition\nobreakspace 1.2.2\null }).
Therefore $\operatorname{Bd}_k(q)\in\mathcal D_k^{\Inert}(F)$.
\end{proof}

The boundary restriction of a probe has a universal property, which we state for the ordinary augmentations $W\to\yo B$ and for the realized augmentations $W\to G_B$ at once.

\begin{lemma}[Inert restrictions are universal under active marks]
\label{lem:actnec-inert-restriction-universal}
Let $\cC=\Mol_n^+$ and $F\in\PSh(\cC)$, and let $\rho\colon\cC\to\cC'$ be either $\id_{\cC}$ or, for $n\geq1$, the realization functor $\rho_n\colon\cC\to\Free_n$.
For $B\in\cC'$, write $G_B^\rho=\Map_{\cC'}(\rho(-),B)\in\PSh(\cC)$, which is $\yo B$ for $\rho=\id_{\cC}$ and $G_B$ for $\rho=\rho_n$ (\lk{definition.8.6.13}{Definition\nobreakspace 8.6.13\null }).
Let $L$ be an essentially small $\infty$-category, and suppose given the following data.
\begin{enumerate}[label=\textup{(\arabic*)}]
  \item Objectwise active transformations $g\Rightarrow D$ and $g\Rightarrow E$ of functors $L\to\cC$, and an objectwise inert transformation $i\colon\rho E\Rightarrow\const_B$.
  \item A map $M\Rightarrow\yo D\times F$ in $\Fun(L,\PSh(\cC))$ and a map $W\to G_B^\rho\times F$ in $\PSh(\cC)$.
\end{enumerate}
Let $W|_E=W\times_{G_B^\rho}\yo E$ be the pullback along $\yo E\Rightarrow G_{\rho E}^\rho\Rightarrow G_B^\rho$.
Then composition with $i$ and with the projection $W|_E\Rightarrow W$ is an equivalence from the space of pairs
\[
  \bigl(\theta\colon D\Rightarrow E\text{ under }g,\quad
  h\colon M\Rightarrow W|_E\text{ over }\yo\theta\text{ and }F\bigr)
\]
to the space of pairs
\[
  \bigl(t\colon\rho D\Rightarrow\const_B\text{ under }\rho g,\quad
  h'\colon M\Rightarrow\const_W\text{ over }t\text{ and }F\bigr).
\]
Moreover, $\theta$ is invertible if and only if the corresponding $t$ is objectwise inert.
\end{lemma}
\begin{proof}[prf:actnec-inert-restriction-universal]
\emph{Step~1: composition with $i$ is an equivalence from the space of $\theta$ to the space of $t$.}
For $\rho=\rho_n$, \lk{corollary.8.1.8}{Corollary\nobreakspace 8.1.8\null } identifies the transformations $D\Rightarrow E$ under $g$ with the transformations $\rho D\Rightarrow\rho E$ under $\rho g$.
In both cases the active and inert arrows of $\cC'$ form a factorization system (\lk{theorem.7.1.41}{Theorem\nobreakspace 7.1.41\null }, \lk{convention.7.1.47}{Convention\nobreakspace 7.1.47\null }, \lk{corollary.2.6.8}{Corollary\nobreakspace 2.6.8\null }), so the objectwise active and objectwise inert transformations form one on $\Fun(L,\cC')$ \cite[{Corollary~9.6.8.16, \href{https://kerodon.net/tag/04PV}{Tag\nobreakspace 04PV}}]{Lur18}.
Hence for every $t$ the space of fillers of the square
\[
  \dg{124}{84.6655pt}{25.09712pt}{25.80402pt}
\]
is contractible.

\emph{Step~2: for fixed $\theta$, composition with the projection is an equivalence from the space of $h$ to the space of $h'$.}
The map $W|_E\Rightarrow\yo E\times F$ is the base change of $W\to G_B^\rho\times F$.
Hence the maps $M\Rightarrow W|_E$ over $\yo E\times F$ are the maps $M\Rightarrow\const_W$ over $G_B^\rho\times F$.

\emph{Step~3: $\theta$ is invertible if and only if $t=i\circ\rho\theta$ is objectwise inert.}
If $\theta$ is invertible, then $t$ is objectwise inert because $i$ is.
Conversely, let $t$ be objectwise inert.
Then $\rho\theta$ is objectwise inert by right cancellation (\lk{proposition.1.2.2}{Proposition\nobreakspace 1.2.2\null }), and so is $\theta$ (\lk{lemma.8.1.9}{Lemma\nobreakspace 8.1.9\null }).
By left cancellation $\theta$ is also objectwise active.
An arrow in both classes is orthogonal to itself (\lk{proposition.1.2.4}{Proposition\nobreakspace 1.2.4\null }), so $\theta$ is invertible.
\end{proof}

\begin{definition}[Globe probes and their boundaries]
\label{def:actnec-globe-probes}
Let $F\in\PSh(\cC)$, with $\mathcal D_k(F)$ and $\mathcal K_k(F)$ as in \lk{definition.8.7.5}{Definition\nobreakspace 8.7.5\null } and $\operatorname{Bd}_k\colon\mathcal K_k(F)\to\mathcal D_k(F)$ as in \lk{lemma.8.7.7}{Lemma\nobreakspace 8.7.7\null }.
We define by simultaneous recursion on $0\leq k\leq n$ categories $\cE_k(F)$, $\cB_k(F)$ and functors $\partial_k\colon\cE_k(F)\to\cB_k(F)$, $p_k\colon\cE_k(F)\to\mathcal K_k(F)$, and $V_k\colon\cB_k(F)\to\mathcal D_k(F)$:
\begin{enumerate}[label=\textup{(\arabic*)}]
  \item\ilb{item:actnec-globe-probes-zero}
  For $k=0$, set $\cE_0(F)=\mathcal K_0(F)$, $\cB_0(F)=\ast$, let $\partial_0\colon\cE_0(F)\to\ast$ be the unique functor, let $p_0=\id_{\mathcal K_0(F)}$, and let $V_0\colon\ast\to\mathcal D_0(F)\simeq\ast$ be the unique functor.
  \item\ilb{item:actnec-globe-probes-step}
  Given $\partial_{k-1}\colon\cE_{k-1}(F)\to\cB_{k-1}(F)$, $p_{k-1}\colon\cE_{k-1}(F)\to\mathcal K_{k-1}(F)$, and $V_{k-1}\colon\cB_{k-1}(F)\to\mathcal D_{k-1}(F)$, define
  \[
    \cB_k(F)=\cE_{k-1}(F)\mathop{\times}_{\cB_{k-1}(F)}\cE_{k-1}(F).
  \]
  Define $V_k\colon\cB_k(F)\to\mathcal D_k(F)$ as the functor sending $(e_-,e_+)\in\cB_k(F)$ (with common boundary $b_0=\partial_{k-1}(e_-)\simeq\partial_{k-1}(e_+)$ and structure maps $\alpha_\pm\colon V_{k-1}(b_0)\to\operatorname{Bd}_{k-1}(p_{k-1}(e_\pm))$) to the $I_k$-diagram whose restriction to $I_{k-1}$ is $V_{k-1}(b_0)$, whose values at $(k-1,-)$ and $(k-1,+)$ are $p_{k-1}(e_-)$ and $p_{k-1}(e_+)$, and whose transitions from $I_{k-1}$ to $(k-1,\pm)$ are the composites of $\alpha_\pm$ with the inert-pullback projections $\operatorname{Bd}_{k-1}(p_{k-1}(e_\pm))\to p_{k-1}(e_\pm)$.
  Define $\cE_k(F)$ as the full subcategory of the comma category
  \[
    (V_k\downarrow\operatorname{Bd}_k)=
    \bigl(\cB_k(F)\times\mathcal K_k(F)\bigr)
    \mathop{\times}_{\mathcal D_k(F)^2}
    \Fun\bigl([1],\mathcal D_k(F)\bigr)
  \]
  spanned by triples $(b,q,\alpha)$ for which
  \[
    u\alpha\colon uV_k(b)\xrightarrow{\ \simeq\ }u\operatorname{Bd}_k(q)
  \]
  is an equivalence in $\Fun(I_k,\cC)$.
  Define $\partial_k\colon\cE_k(F)\to\cB_k(F)$ by $(b,q,\alpha)\mapsto b$ and $p_k\colon\cE_k(F)\to\mathcal K_k(F)$ by $(b,q,\alpha)\mapsto q$.
\end{enumerate}
Thus a morphism $(b,q,\alpha)\to(b',q',\alpha')$ in $\cE_k(F)$ consists of morphisms $v\colon b\to b'$ and $f\colon q\to q'$ together with a homotopy-commutative square in $\mathcal D_k(F)$,
\[
  \dg{125}{126.10753pt}{28.92252pt}{30.51135pt}
\]
\end{definition}

\begin{lemma}[Boundary data are marked diagrams with inert transitions]
\label{lem:actnec-boundary-data-diagrams}
For every $0\leq k\leq n$ and $F\in\PSh(\Mol_n^+)$, the functor $V_k$ of \lk{definition.8.7.9}{Definition\nobreakspace 8.7.9\null } restricts to an equivalence
\[
  V_k\colon\cB_k(F)\xrightarrow{\ \simeq\ }\mathcal D_k^{\Inert}(F),
\]
natural in $F$.
\end{lemma}
\begin{proof}[prf:actnec-boundary-data-diagrams]
We induct on $k$.
For $k=0$ both categories are terminal.
Let $1\leq k\leq n$, put $r=k-1$, and assume that $V_r$ is an equivalence onto $\mathcal D_r^{\Inert}(F)$.

\emph{Step~1: $\cE_r(F)$ is the category of marked cones on $I_r$.}
Let $g_r^{\triangleright}\colon I_r^{\triangleright}\to\cC$ extend $g_r$ by the standard face maps to the value $J_r^nc_r$ at the cone point.
Let $\mathcal T_r$ be the category of diagrams $Y\colon I_r^{\triangleright}\to\mathcal A_F$ with inert target transitions, equipped with an objectwise active mark $g_r^{\triangleright}\Rightarrow uY$.
Such a diagram consists of
\begin{enumerate}[label=\textup{(\alph*)}]
  \item its restriction $X\in\mathcal D_r^{\Inert}(F)$ to $I_r$,
  \item its value $q=(J_r^nc_r\actto B,\,W\to\yo B,\,W\to F)\in\mathcal K_r(F)$ at the cone point, and
  \item a map $X\Rightarrow\const_q$ of marked labelled diagrams whose target $uX\Rightarrow\const_B$ is objectwise inert.
\end{enumerate}
By \lk{lemma.8.7.8}{Lemma\nobreakspace 8.7.8\null } with $\rho=\id_{\cC}$, $L=I_r$, $g=g_r$ and $E=\partial_\bullet B$, composition with the projections $\operatorname{Bd}_r(q)\Rightarrow\const_q$ is an equivalence from the space of maps $\alpha\colon X\to\operatorname{Bd}_r(q)$ in $\mathcal D_r(F)$ to the space of maps $X\Rightarrow\const_q$, under which $u\alpha$ is invertible if and only if $uX\Rightarrow\const_B$ is objectwise inert.
This holds for all $X$ and $q$, so composition with the projections is an equivalence
\[
  \bigl\{(X,q,\alpha)\in(\mathcal D_r^{\Inert}(F)\downarrow\operatorname{Bd}_r)\;\big|\;u\alpha\text{ is invertible}\bigr\}
  \xrightarrow{\ \simeq\ }\mathcal T_r
\]
over $\mathcal D_r^{\Inert}(F)\times\mathcal K_r(F)$.
By the induction hypothesis, $V_r$ identifies $\cE_r(F)$ with the left side.
Under the resulting equivalence $\cE_r(F)\simeq\mathcal T_r$, the functor $\partial_r$ is restriction to $I_r$ and $p_r$ is evaluation at the cone point.

\emph{Step~2: gluing two cones.}
The maximal elements of $I_k$ are $(r,-)$ and $(r,+)$, and every chain of $I_k$ contains at most one of them.
Hence $I_k$ is the pushout in $\CatInf$ of two copies of $I_r^{\triangleright}$ along $I_r$, and $g_k$ restricts to $g_r^{\triangleright}$ on both.
A mark of an $I_k$-diagram is objectwise active, and its target transitions are inert, if and only if this holds on the two cones.
We obtain the equivalences
\[
  \cB_k(F)=\cE_r(F)\mathop{\times}_{\cB_r(F)}\cE_r(F)
  \simeq\mathcal T_r\mathop{\times}_{\mathcal D_r^{\Inert}(F)}\mathcal T_r
  \simeq\mathcal D_k^{\Inert}(F),
\]
whose composite is $V_k$ by the description of $V_k$ in \lk{section*.1000}{Definition\nobreakspace 8.7.9\null \nobreakspace\textup{{\textup  {(2)}}\null }}.
All constructions are natural in $F$.
\end{proof}

\begin{lemma}[Forgetting boundary refinements is a reflection]
\label{lem:actnec-probe-refinement-adjunction}
For $0\leq k\leq n$, the functor $p_k\colon\cE_k(F)\to\mathcal K_k(F)$ (\lk{definition.8.7.9}{Definition\nobreakspace 8.7.9\null }) has a fully faithful right adjoint $s_k$.
For $k\geq1$, its value at $q$ is a triple $(b_q,q,\alpha_q)$ in which $\alpha_q\colon V_k(b_q)\to\operatorname{Bd}_k(q)$ is an equivalence.
The unit and counit are natural in $F$.
\end{lemma}
\begin{proof}[prf:actnec-probe-refinement-adjunction]
For $k=0$ we have $p_0=\id$.
Let $k\geq1$.
By \lk{lemma.8.7.7}{Lemma\nobreakspace 8.7.7\null } and \lk{lemma.8.7.10}{Lemma\nobreakspace 8.7.10\null }, there are a functor $\mathcal K_k(F)\to\cB_k(F)$, $q\mapsto b_q$, and a natural equivalence $\alpha_q\colon V_k(b_q)\xrightarrow{\simeq}\operatorname{Bd}_k(q)$.
Put $s_k(q)=(b_q,q,\alpha_q)$.

For $e=(b,q,\alpha)\in\cE_k(F)$ and $q'\in\mathcal K_k(F)$, \lk{section*.1000}{Definition\nobreakspace 8.7.9\null \nobreakspace\textup{{\textup  {(2)}}\null }} gives
\[
  \Map_{\cE_k(F)}\bigl(e,s_k(q')\bigr)
  \simeq\Map_{\cB_k(F)}(b,b_{q'})
  \mathop{\times}_{\Map_{\mathcal D_k(F)}(V_k(b),\operatorname{Bd}_k(q'))}
  \Map_{\mathcal K_k(F)}(q,q'),
\]
where the left map of the pullback is $v\mapsto\alpha_{q'}\circ V_k(v)$.
It is an equivalence because $V_k$ is fully faithful and $\alpha_{q'}$ is invertible.
Hence $p_k$ induces an equivalence
\[
  \Map_{\cE_k(F)}\bigl(e,s_k(q')\bigr)
  \xrightarrow{\ \simeq\ }
  \Map_{\mathcal K_k(F)}\bigl(p_k(e),q'\bigr),
\]
natural in $e$ and $q'$.
Thus $s_k$ is right adjoint to $p_k$ with counit $p_ks_k=\id$, and it is fully faithful.
The functors $V_k$ and $\operatorname{Bd}_k$ are natural in $F$, so the adjunction is as well.
\end{proof}

\subsection{Ambient globe probes}

\begin{lemma}[Active arrows out of a globe bound the dimension]
\label{lem:actnec-globe-active-dimension}
With \lk{convention.8.7.2}{Convention\nobreakspace 8.7.2\null }, let $0\leq j\leq n$ and let $J_j^nc_j\actto P$ be an active arrow of $\Mol_n^+$.
Then $\rho_nP\in\cF_j^0$.
\end{lemma}
\begin{proof}[prf:actnec-globe-active-dimension]
The realized functor $c_j\simeq\rho_nJ_j^nc_j\to\rho_nP$ is active (\lk{section*.878}{Proposition\nobreakspace 8.2.36\null \nobreakspace\textup{{\textup  {(ii)}}\null }}, \lk{lemma.8.1.9}{Lemma\nobreakspace 8.1.9\null }).
By \lk{lemma.3.1.9}{Lemma\nobreakspace 3.1.9\null } it is the mark of a $j$-molecule, so $\rho_nP\in\rho_j(\Mol_j^+)\subseteq\cF_j^0$ (\lk{section*.986}{Lemma\nobreakspace 8.7.1\null \nobreakspace\textup{{\textup  {(i)}}\null }}).
\end{proof}

\begin{definition}[Ambient globe probes]
\label{def:amb-globe-probes}
Fix $1\leq k\leq n$ and $F\in\PSh(\Mol_n^+)$, with \lk{convention.8.7.2}{Convention\nobreakspace 8.7.2\null }, $\cE_k(F)$, $\cB_k(F)$, and $V_k\colon\cB_k(F)\to\cD_k(F)$ as in \lk{definition.8.7.9}{Definition\nobreakspace 8.7.9\null }.
Let $\cA_F^{\mathrm{real}}=\cG_{\mathrm{real}}^0\times_{\PSh(\Mol_n^+)}\PSh(\Mol_n^+)_{/F}$ be the category of labelled realized presentations in $\cG_{\mathrm{real}}^0$, with target projection $u_{\mathrm{real}}\colon\cA_F^{\mathrm{real}}\to\cF_n^0$.
Write $\cA_{F,k}^{\mathrm{real},\mathrm{mk}}$ for the pullback $\cA_F^{\mathrm{real}}\times_{\Free_n}(\cF_k^0)_{c_k/}$ of labelled realized presentations $(B,W,\lambda)$ equipped with $B\in\cF_k^0$ and a (not necessarily active) mark $p\colon c_k\to B$.
Define the category of marked $I_k$-diagrams of labelled realized presentations by
\[
  \cD_k^{\mathrm{real}}(F)
  =\Fun\bigl(I_k,\cA_F^{\mathrm{real}}\bigr)\mathop{\times}_{\Fun(I_k,\Free_n)}\Fun(I_k,\Free_n)_{\rho_n g_k/},
\]
with two functors:
\begin{enumerate}[label=\textup{(\arabic*)}]
  \item $V_k^{\mathrm{real}}\colon\cB_k(F)\to\cD_k^{\mathrm{real}}(F)$, obtained from $V_k$ by composing each augmentation $M_{j,\epsilon}\to \yo D_{j,\epsilon}$ with $\yo D_{j,\epsilon}\to G_{\rho_n D_{j,\epsilon}}$ (\lk{section*.987}{Lemma\nobreakspace 8.7.1\null \nobreakspace\textup{{\textup  {(ii)}}\null }}) and applying $\rho_n$ to the active mark $g_k\Rightarrow uV_k(b)$;
  \item $\const_k^{\mathrm{mk}}\colon\cA_{F,k}^{\mathrm{real},\mathrm{mk}}\to\cD_k^{\mathrm{real}}(F)$, sending $(B,p,W,\lambda)$ to the constant $I_k$-diagram at $(B,W,\lambda)$ marked by $\rho_n g_k\Rightarrow\const_{c_k}\xrightarrow{\const_p}\const_B$.
\end{enumerate}
The category of \emph{ambient $k$-globe probes} $\widehat{\cE}_k(F)$ is the full subcategory of the comma category $(V_k^{\mathrm{real}}\downarrow\const_k^{\mathrm{mk}})$ spanned by triples $(b,(B,p,W,\lambda),\gamma)$ such that for every $(j,\epsilon)\in I_k$, the underlying cocone map $u_{\mathrm{real}}\gamma_{j,\epsilon}\colon\rho_n D_{j,\epsilon}\to B$ is inert in $\Free_k$.
Write $\widehat\partial_k\colon\widehat{\cE}_k(F)\to\cB_k(F)$ for the first projection.
Define the comparison functor
\[
  I\colon\cE_k(F)\longrightarrow\widehat{\cE}_k(F)
  \qquad\textnormal{over }\cB_k(F)
\]
by sending $(b,q,\alpha)$ (with $q=(J_k^n c_k\xactto[p_Q]Q,\,W\to \yo Q,\,\lambda)$) to $(b,(\rho_n Q,\rho_n p_Q,W\to G_{\rho_n Q},\lambda),\gamma_\alpha)$, where $\gamma_\alpha$ is the composite of $\alpha$ with the inert inclusions $\operatorname{Bd}_k(q)_{j,\epsilon}\to(\rho_n Q,W\to G_{\rho_n Q},\lambda)$ (\lk{lemma.3.1.9}{Lemma\nobreakspace 3.1.9\null }, \lk{section*.987}{Lemma\nobreakspace 8.7.1\null \nobreakspace\textup{{\textup  {(ii)}}\null }}).
\end{definition}

Unpacked explicitly, an object of $\widehat{\cE}_k(F)$ over $b\in\cB_k(F)$ consists of:
\begin{enumerate}[label=\textup{(\arabic*)}]
  \item a free category $B\in\cF_k^0$ and a mark $p\colon c_k\to B$;
  \item a realized presentation $(B,W)\in\cG_{\mathrm{real}}^0$ and a label $\lambda\colon W\to F$;
  \item a coherent cocone from $V_k^{\mathrm{real}}(b)$ to $(B,W,\lambda)$ in $\cA_F^{\mathrm{real}}$ with inert underlying maps $\rho_n D_{j,\epsilon}\inertto B$;
  \item an identification in $\Map_{\Fun(I_k,\Catn{n})}(\rho_n g_k,\const_B)$ between $\rho_n g_k\Rightarrow\rho_n uV_k(b)\Rightarrow\const_B$ and $\rho_n g_k\Rightarrow\const_{c_k}\xrightarrow{\const_p}\const_B$.
\end{enumerate}

\begin{proposition}[Relative realization equivalence of ambient probes]
\label{prop:amb-probe-equivalence}
Let $1\leq k\leq n$ and $F\in\PSh(\Mol_n^+)$, with \lk{convention.8.7.2}{Convention\nobreakspace 8.7.2\null }.
The functor $I\colon\cE_k(F)\to\widehat{\cE}_k(F)$ of \lk{definition.8.7.13}{Definition\nobreakspace 8.7.13\null } admits a functor $S\colon\widehat{\cE}_k(F)\to\cE_k(F)$ over $\cB_k(F)$ and natural transformations
\[
  IS\Longrightarrow\id_{\widehat{\cE}_k(F)},
  \qquad
  \id_{\cE_k(F)}\Longrightarrow SI
\]
over $\cB_k(F)$.
Consequently, for every functor $\cA\to\cB_k(F)$ of small $\infty$-categories, $I$ induces an equivalence
\[
  \abs{\cE_k(F)\mathop{\times}_{\cB_k(F)}\cA}
  \xrightarrow{\ \simeq\ }
  \abs{\widehat{\cE}_k(F)\mathop{\times}_{\cB_k(F)}\cA}.
\]
In particular, $\partial_k\colon\cE_k(F)\to\cB_k(F)$ is a realization fibration if and only if $\widehat\partial_k\colon\widehat{\cE}_k(F)\to\cB_k(F)$ is a realization fibration.
\end{proposition}
\begin{proof}[prf:amb-probe-equivalence]
\emph{Step~1: the support of an ambient mark.}
Composing augmentations with $\yo\widetilde Q\to G_{\rho_n\widetilde Q}$ and applying $\rho_n$ to marks defines a functor
\[
  R\colon\cK_k(F)\longrightarrow\cA_{F,k}^{\mathrm{real},\mathrm{mk}},
  \qquad
  \bigl(\tilde p\colon J_k^nc_k\actto\widetilde Q,\,W\to\yo\widetilde Q,\,\lambda\bigr)
  \longmapsto
  \bigl(\rho_n\widetilde Q,\,\rho_n\tilde p,\,W\to G_{\rho_n\widetilde Q},\,\lambda\bigr)
\]
(\lk{lemma.8.7.12}{Lemma\nobreakspace 8.7.12\null }, \lk{section*.987}{Lemma\nobreakspace 8.7.1\null \nobreakspace\textup{{\textup  {(ii)}}\null }}).
We show that $R$ has a right adjoint.
Let $x=(B,p,W,\lambda)\in\cA_{F,k}^{\mathrm{real},\mathrm{mk}}$, and factor its mark in $\Free_n$ (\lk{corollary.2.6.8}{Corollary\nobreakspace 2.6.8\null }) as
\[
  c_k\xactto[p_Q]Q\xinertto[j]B.
\]
Because $n\geq k\geq1$, the active functor $p_Q$ lifts to an active arrow $\tilde p_Q\colon J_k^nc_k\actto\widetilde Q$ of $\Mol_n^+$ with $\rho_n\widetilde Q\simeq Q$ (\lk{lemma.8.1.7}{Lemma\nobreakspace 8.1.7\null }).
The support pullback $W_Q=W\times_{G_B}\yo\widetilde Q\to\yo\widetilde Q$ lies in $\cG_n^0$ (\lk{section*.964}{Lemma\nobreakspace 8.6.15\null \nobreakspace\textup{{\textup  {(iii)}}\null }}, \lk{section*.987}{Lemma\nobreakspace 8.7.1\null \nobreakspace\textup{{\textup  {(ii)}}\null }}), so $q_x=(\tilde p_Q,\,W_Q,\,\lambda\circ\pr_1)$ is an object of $\cK_k(F)$.
By \lk{lemma.8.7.8}{Lemma\nobreakspace 8.7.8\null } with $\rho=\rho_n$, $L=\ast$, $g=J_k^nc_k$ and $E=\widetilde Q$, composition with the map
\[
  \varepsilon_x=(j,\pr_1)\colon R(q_x)\longrightarrow x
\]
is an equivalence $\Map_{\cK_k(F)}(q,q_x)\xrightarrow{\simeq}\Map_{\cA_{F,k}^{\mathrm{real},\mathrm{mk}}}(R(q),x)$, natural in $q$.
Hence $x\mapsto q_x$ is a right adjoint of $R$ with counit $\varepsilon$.
Let $\eta$ be the unit.

\emph{Step~2: $\widehat{\cE}_k(F)$ is the pullback of $\cE_k(F)$ along $x\mapsto q_x$.}
Write $(-)^{\mathrm{real}}\colon\cD_k(F)\to\cD_k^{\mathrm{real}}(F)$ for the functor that composes augmentations with $\yo D\to G_{\rho_nD}$ and applies $\rho_n$ to marks, so that $V_k^{\mathrm{real}}(b)=V_k(b)^{\mathrm{real}}$.
The face inclusions and the pullback projections define a map $\iota_q\colon\operatorname{Bd}_k(q)^{\mathrm{real}}\to\const_k^{\mathrm{mk}}(R(q))$, natural in $q\in\cK_k(F)$.
For $x$ as in Step~1, put
\[
  \zeta_x\colon\operatorname{Bd}_k(q_x)^{\mathrm{real}}
  \xrightarrow{\ \iota_{q_x}\ }\const_k^{\mathrm{mk}}\bigl(R(q_x)\bigr)
  \xrightarrow{\ \const_k^{\mathrm{mk}}(\varepsilon_x)\ }\const_k^{\mathrm{mk}}(x).
\]
The target of $\zeta_x$ is the objectwise inert transformation $\rho_n\partial_\bullet\widetilde Q\Rightarrow\const_Q\Rightarrow\const_B$, and pullback pasting gives
\[
  W_Q\mathop{\times}_{\yo\widetilde Q}\yo\partial_\bullet\widetilde Q
  \;\simeq\;
  W\mathop{\times}_{G_B}\yo\partial_\bullet\widetilde Q.
\]
By \lk{lemma.8.7.8}{Lemma\nobreakspace 8.7.8\null } with $\rho=\rho_n$, $L=I_k$, $g=g_k$ and $E=\partial_\bullet\widetilde Q$, the map
\begin{equation}\label{eq:amb-support-boundary}
  \Map_{\cD_k(F)}\bigl(X,\operatorname{Bd}_k(q_x)\bigr)
  \longrightarrow
  \Map_{\cD_k^{\mathrm{real}}(F)}\bigl(X^{\mathrm{real}},\const_k^{\mathrm{mk}}(x)\bigr),
  \qquad
  \beta\longmapsto\zeta_x\circ\beta^{\mathrm{real}},
\end{equation}
is an equivalence for every $X\in\cD_k(F)$, natural in $X$ and $x$, and $u\beta$ is invertible if and only if the target of $\zeta_x\circ\beta^{\mathrm{real}}$ is objectwise inert.
Inertness does not depend on the ambient dimension (\lk{section*.94}{Lemma\nobreakspace 1.2.17\null \nobreakspace\textup{{\textup  {(ii)}}\null }}).
Taking $X=V_k(b)$, we obtain an equivalence over $\cB_k(F)$,
\[
  \cE_k(F)\mathop{\times}_{p_k,\,\cK_k(F)}\cA_{F,k}^{\mathrm{real},\mathrm{mk}}
  \xrightarrow{\ \simeq\ }\widehat{\cE}_k(F),
  \qquad
  \bigl((b,q_x,\beta),x\bigr)\longmapsto\bigl(b,x,\zeta_x\circ\beta^{\mathrm{real}}\bigr).
\]
Let $S\colon\widehat{\cE}_k(F)\to\cE_k(F)$ be its inverse followed by the first projection.

\emph{Step~3: the natural transformations over $\cB_k(F)$.}
By \lk{definition.8.7.13}{Definition\nobreakspace 8.7.13\null }, $I(b,q,\alpha)=(b,R(q),\iota_q\circ\alpha^{\mathrm{real}})$.
Let $(b,x,\gamma)\in\widehat{\cE}_k(F)$ and $S(b,x,\gamma)=(b,q_x,\beta)$.
Then
\[
  \const_k^{\mathrm{mk}}(\varepsilon_x)\circ\iota_{q_x}\circ\beta^{\mathrm{real}}
  =\zeta_x\circ\beta^{\mathrm{real}}\simeq\gamma,
\]
so $(\id_b,\varepsilon_x)$ is a morphism $IS(b,x,\gamma)\to(b,x,\gamma)$.
It is natural in $(b,x,\gamma)$ and defines $IS\Rightarrow\id$ over $\cB_k(F)$.

Let $(b,q,\alpha)\in\cE_k(F)$.
By naturality of $\iota$ and the triangle identity $\varepsilon_{R(q)}\circ R(\eta_q)\simeq\id$,
\[
  \zeta_{R(q)}\circ\bigl(\operatorname{Bd}_k(\eta_q)\circ\alpha\bigr)^{\mathrm{real}}
  \simeq\const_k^{\mathrm{mk}}\bigl(\varepsilon_{R(q)}\circ R(\eta_q)\bigr)\circ\iota_q\circ\alpha^{\mathrm{real}}
  \simeq\iota_q\circ\alpha^{\mathrm{real}}.
\]
By \lk{equation.8.6}{Equation\nobreakspace 8.6\null }, $SI(b,q,\alpha)\simeq(b,\,q_{R(q)},\,\operatorname{Bd}_k(\eta_q)\circ\alpha)$, so $(\id_b,\eta_q)$ is a morphism $(b,q,\alpha)\to SI(b,q,\alpha)$.
It is natural in $(b,q,\alpha)$ and defines $\id\Rightarrow SI$ over $\cB_k(F)$.

\emph{Step~4: relative realization equivalence and realization fibrations.}
For every functor $\cA\to\cB_k(F)$ of small $\infty$-categories, pulling back $I$, $S$, $IS\Rightarrow\id$, and $\id\Rightarrow SI$ along $\cA\to\cB_k(F)$ produces base-changed functors $I_\cA,S_\cA$ with natural transformations $I_\cA S_\cA\Rightarrow\id$ and $\id\Rightarrow S_\cA I_\cA$.
Groupoid completion sends natural transformations to homotopies, so $\abs{I_\cA}$ and $\abs{S_\cA}$ are inverse equivalences.
In the comparison morphism from the base-change square of $\abs{\cE_k(F)\times_{\cB_k(F)}\cA}$ to that of $\abs{\widehat{\cE}_k(F)\times_{\cB_k(F)}\cA}$, the bottom maps are identities and the top maps are the equivalences $\abs{I_\cA}$ and $\abs{I}$.
Hence one square is cartesian in $\Spa$ if and only if the other is, so $\partial_k$ is a realization fibration if and only if $\widehat\partial_k$ is (\lk{definition.8.4.2}{Definition\nobreakspace 8.4.2\null }).
\end{proof}

\needspace{6\baselineskip}
The strips of \lk{construction.8.6.20}{Construction\nobreakspace 8.6.20\null } are attached along morphisms of boundary data, and we now index them by morphisms of $\cB_k(F)$ so that initial and terminal profiles are objects over which ambient probes lie.

\begin{definition}[Marked boundary strip system]
\label{def:amb-boundary-strip-system}
Let $2\leq k\leq n$, set $i=k-1\geq1$, and let $F\in\PSh(\Mol_n^+)$, with \lk{convention.8.7.2}{Convention\nobreakspace 8.7.2\null }, $\cB_k(F)$ and $V_k$ as in \lk{definition.8.7.9}{Definition\nobreakspace 8.7.9\null }, and $V_k^{\mathrm{real}}\colon\cB_k(F)\to\cD_k^{\mathrm{real}}(F)$ as in \lk{definition.8.7.13}{Definition\nobreakspace 8.7.13\null }.
A \emph{marked boundary strip system} of dimension $k$ over $F$ is a pair $(f,Z)$ consisting of
\begin{enumerate}[label=\textup{(\arabic*)}]
  \item\ilb{item:amb-boundary-strip-system-diagram}
  a morphism $f\colon b\to b'$ in $\cB_k(F)$, and
  \item\ilb{item:amb-boundary-strip-system-shape}
  a strip shape $Z=(m,J)\in\{\sC,\sU,\sV,\sT,\sH,\sQ\}$ (\lk{construction.8.6.20}{Construction\nobreakspace 8.6.20\null }).
\end{enumerate}
For fixed $Z$, a morphism of strip systems is a morphism in the arrow category $\operatorname{Ar}(\cB_k(F))=\Fun([1],\cB_k(F))$, and a coherent family of strip systems indexed by an $\infty$-category $\cK$ is a functor $\cK\to\operatorname{Ar}(\cB_k(F))$.
The system $(f,Z)$ carries the following derived data, all functorial on $\operatorname{Ar}(\cB_k(F))$.
\begin{enumerate}[label=\textup{(\alph*)}]
  \item\ilb{item:amb-boundary-strip-system-active}
  The morphism $V_k^{\mathrm{real}}(f)\colon V_k^{\mathrm{real}}(b)\to V_k^{\mathrm{real}}(b')$ of $\cD_k^{\mathrm{real}}(F)$ is an $I_k$-diagram (\lk{notation.8.7.4}{Notation\nobreakspace 8.7.4\null }) of labelled morphisms in $\cG_{\mathrm{real}}^0$ over $F$,
  \[
    (\beta_{j,\epsilon},v_{j,\epsilon})\colon(D_{j,\epsilon},M_{j,\epsilon})\longrightarrow(E_{j,\epsilon},M'_{j,\epsilon})
    \qquad\bigl((j,\epsilon)\in I_k\bigr),
  \]
  with $D_{j,\epsilon},E_{j,\epsilon}\in\cF_j^0$ (\lk{lemma.8.7.12}{Lemma\nobreakspace 8.7.12\null }) and inert transition maps (\lk{lemma.8.7.10}{Lemma\nobreakspace 8.7.10\null }).
  \item\ilb{item:amb-boundary-strip-system-marks}
  The markings $\rho_n g_k\Rightarrow D_\bullet$ and $\rho_n g_k\Rightarrow E_\bullet$ of $V_k^{\mathrm{real}}(b)$ and $V_k^{\mathrm{real}}(b')$ are objectwise active (\lk{definition.8.7.5}{Definition\nobreakspace 8.7.5\null }), and $\beta_\bullet$ is a morphism under $\rho_n g_k$.
  Hence each $\beta_{j,\epsilon}$ is active by left cancellation (\lk{section*.86}{Proposition\nobreakspace 1.2.15\null \nobreakspace\textup{{\textup  {(iv)}}\null }}).
  When only the data of~\lk{section*.1007}{\textup{{\textup  {(a)}}\null }} and~\lk{section*.1008}{\textup{{\textup  {(b)}}\null }} matter we write the system as $(\beta_\bullet,v_\bullet,Z)$.
  For each $(j,\epsilon)\in I_k$, write $(U_{j,\epsilon}^Z,P_{j,\epsilon}^Z)$ for the endpoint strip of \lk{construction.8.6.20}{Construction\nobreakspace 8.6.20\null } attached to $(\beta_{j,\epsilon},v_{j,\epsilon})$.
  \item\ilb{item:amb-boundary-strip-system-profiles}
  For $0\leq s\leq m$, the $s$-th endpoint profile of $(f,Z)$ is $b'$ if $s\in J$ (a replaced endpoint, carrying $E_\bullet$) and $b$ otherwise (carrying $D_\bullet$).
  The \emph{initial} and \emph{terminal profiles} are the endpoint profiles at $s=0$ and $s=m$.
  They are the values at $f$ of the functors $s_Z,t_Z\colon\operatorname{Ar}(\cB_k(F))\to\cB_k(F)$ given by
  \[
    (s_Z,t_Z)=
    \begin{cases}
      (\ev_0,\ev_0) & Z\in\{\sC,\sH\},\\
      (\ev_0,\ev_1) & Z=\sU,\\
      (\ev_1,\ev_0) & Z=\sV,\\
      (\ev_1,\ev_1) & Z\in\{\sT,\sQ\}.
    \end{cases}
  \]
  We also write $S=s_Z(f)$ and $T=t_Z(f)$, and use the same letters for the realized profiles $V_k^{\mathrm{real}}(S)$ and $V_k^{\mathrm{real}}(T)$.
  A probe over $S$ or $T$ is an object of the fibre of $\widehat\partial_k$ over that object of $\cB_k(F)$.
  \item\ilb{item:amb-boundary-strip-system-collapse}
  For $Z\in\{\sC,\sV,\sT\}$, let $w_Z\colon t_Z\Rightarrow s_Z$ be the natural transformation of functors $\operatorname{Ar}(\cB_k(F))\to\cB_k(F)$ given by $w_{\sC}=\id_{\ev_0}$, $w_{\sT}=\id_{\ev_1}$, and $w_{\sV}\colon\ev_0\Rightarrow\ev_1$ the tautological transformation with component $f$ at $f$.
  \item\ilb{item:amb-boundary-strip-system-halves}
  For $Z_{21}\in\{\sH,\sQ\}$, the halves of $(f,Z_{21})$ are $(f,Z_1)$ and $(f,Z_2)$ with $(Z_1,Z_2)=(\sU,\sV)$ for $\sH$ and $(Z_1,Z_2)=(\sV,\sU)$ for $\sQ$; their consecutive profiles are $S=s_{Z_{21}}(f)$, $M=t_{Z_1}(f)=s_{Z_2}(f)$, and $T=t_{Z_{21}}(f)$.
\end{enumerate}
\end{definition}

\needspace{6\baselineskip}
\begin{construction}[The ambient normalization tower]
\label{con:amb-normalization-tower}
Let $2\leq k\leq n$ with $i=k-1$, let $F\in\PSh(\Mol_n^+)$, and let $(\beta_\bullet,v_\bullet,Z)$ be a marked boundary strip system (\lk{definition.8.7.15}{Definition\nobreakspace 8.7.15\null }).
For $0\leq j\leq i$, let $I_k^{\leq j}\hookrightarrow I_k$ be the full subposet on pairs $(s,\epsilon)$ with $s\leq j$.
Define the level-$0$ ambient configuration and its collapse target by colimits in $\Catn{j+1}$ and in $\mathsf{Aug}_{\mathrm{real}}(\Mol_n^+)$,
\begin{equation}\label{eq:amb-tower-zero}
  \begin{equations*}[rL1rL][t]
    A_j^{(0)}          &= \colim_{(s,\epsilon)\in I_k^{\leq j}} U_{s,\epsilon}^Z,
    & P_j^{(0)}        &= \colim_{(s,\epsilon)\in I_k^{\leq j}} P_{s,\epsilon}^Z,\\
    B_j^{\mathrm{col}} &= \colim_{(s,\epsilon)\in I_k^{\leq j}} B_{s,\epsilon}^{\mathrm{col},Z},
    & M_j^{\mathrm{col}} &= \colim_{(s,\epsilon)\in I_k^{\leq j}} M_{s,\epsilon}^{\mathrm{col},Z},
  \end{equations*}
\end{equation}
where $(B_{s,\epsilon}^{\mathrm{col},Z},M_{s,\epsilon}^{\mathrm{col},Z})$ is $(D_{s,\epsilon},M_{s,\epsilon})$ if $Z=\sC$ and $(E_{s,\epsilon},M'_{s,\epsilon})$ otherwise.
Recursively, for $1\leq r<j\leq i$, form the pushouts in $\Catn{j+1}$ and in $\mathsf{Aug}_{\mathrm{real}}(\Mol_n^+)$ along the positive cancellation inclusion of \lk{lemma.8.6.22}{Lemma\nobreakspace 8.6.22\null },
\begin{equation}\label{eq:amb-tower-step}
  \begin{equations*}[rL][t]
    A_j^{(r)} &= A_j^{(r-1)}\mathop{\amalg}_{A_r^{(r-1)}}\Gamma_{r+1}\bigl(A_r^{(r-1)}\bigr),\\
    P_j^{(r)} &= P_j^{(r-1)}\mathop{\amalg}_{P_r^{(r-1)}}\Gamma_{r+1}\bigl(P_r^{(r-1)}\bigr).
  \end{equations*}
\end{equation}
\end{construction}

\begin{lemma}[Properties of the ambient normalization tower]
\label{lem:amb-normalization-tower}
Let $(A_j^{(r)},P_j^{(r)})$ and $(B_j^{\mathrm{col}},M_j^{\mathrm{col}})$ be the ambient normalization tower of \lk{construction.8.7.16}{Construction\nobreakspace 8.7.16\null } for a marked boundary strip system $(\beta_\bullet,v_\bullet,Z)$ of dimension $k\geq2$ ($i=k-1$).
For every $0\leq j\leq i$ at $r=0$ and every $1\leq r<j\leq i$:
\begin{enumerate}[label=\textup{(\roman*)}]
  \item\ilb{item:amb-normalization-tower-realized}
  $A_j^{(r)}\in\Free_{j+1}$ and $B_j^{\mathrm{col}}\in\Free_j$.
  In \lk{equation.8.7}{Equation\nobreakspace 8.7\null } and~\lk{equation.8.8}{Equation\nobreakspace 8.8\null }, the free categories are the realizations of the corresponding computad colimits, and the presentations are colimits in $\PSh(\Mol_n^+)$ augmented over them.
  Both $(A_j^{(r)},P_j^{(r)})$ and $(B_j^{\mathrm{col}},M_j^{\mathrm{col}})$ belong to $\cG_{\mathrm{real}}^0$, with $A_j^{(r)}\in\cF_{j+1}^0$ and $B_j^{\mathrm{col}}\in\cF_j^0$.
  \item\ilb{item:amb-normalization-tower-inert}
  All canonical inclusions $A_{j'}^{(r)}\to A_j^{(r)}$ ($r<j'<j$, and $0\leq j'<j$ when $r=0$) are inert in $\Free_{j+1}$; for $r\geq1$, the canonical maps $A_r^{(r-1)}\to A_j^{(r)}$, $A_j^{(r-1)}\to A_j^{(r)}$, and $\Gamma_{r+1}(A_r^{(r-1)})\to A_j^{(r)}$ are also inert in $\Free_{j+1}$.
  \item\ilb{item:amb-normalization-tower-collapse}
  The strip collapses of \lk{section*.979}{Proposition\nobreakspace 8.6.21\null \nobreakspace\textup{{\textup  {(ii)}}\null }} induce coherent collapse morphisms $(A_j^{(r)},P_j^{(r)})\to(B_j^{\mathrm{col}},M_j^{\mathrm{col}})$ and labels $P_j^{(r)}\to F$ commuting with all inclusions of~\lk{section*.1013}{\textup{{\textup  {(ii)}}\null }}.
  \item\ilb{item:amb-normalization-tower-functorial}
  For fixed $Z$, the tower and its collapse morphisms are functors on $\operatorname{Ar}(\cB_k(F))$, that is, functorial on arbitrary (not necessarily inert) coherent diagrams of marked boundary strip systems, and they are natural across the half-cylinder, middle-face, and collapse maps of \lk{proposition.8.6.21}{Proposition\nobreakspace 8.6.21\null }.
\end{enumerate}
\end{lemma}
\begin{proof}[prf:amb-normalization-tower]
We induct on $r\geq0$.
At $r=0$, the diagrams $I_k^{\leq j}\to\Free_{j+1}$ ($U_{s,\epsilon}^Z$) and $I_k^{\leq j}\to\Free_j$ ($B_{s,\epsilon}^{\mathrm{col},Z}$) have inert transitions (\lk{section*.981}{Proposition\nobreakspace 8.6.21\null \nobreakspace\textup{{\textup  {(iv)}}\null }}).
By \lk{theorem.2.6.2}{Theorem\nobreakspace 2.6.2\null } and \lk{lemma.2.1.7}{Lemma\nobreakspace 2.1.7\null }, their colimits in $\Catn{j+1}$ and $\Catn{j}$ coincide with the realizations of their computad colimits, have inert colimit cocones, and satisfy $A_j^{(0)}\in\Free_{j+1}$ and $B_j^{\mathrm{col}}\in\Free_j$.
For $0\leq j'<j\leq i$, the map $A_{j'}^{(0)}\to A_j^{(0)}$ is induced on computad colimits by $I_k^{\leq j'}\hookrightarrow I_k^{\leq j}$, hence is inert (\lk{theorem.2.6.2}{Theorem\nobreakspace 2.6.2\null }).
The natural collapses of \lk{section*.979}{Proposition\nobreakspace 8.6.21\null \nobreakspace\textup{{\textup  {(ii)}}\null }} induce $(A_j^{(0)},P_j^{(0)})\to(B_j^{\mathrm{col}},M_j^{\mathrm{col}})$ over $F$.

We check membership in the small families at $r=0$.
The pairs $(D_{s,\epsilon},M_{s,\epsilon})$ and $(E_{s,\epsilon},M'_{s,\epsilon})$ are realized composites of presentations in $\cG_n^0$, so they lie in $\cG_{\mathrm{real}}^0$ (\lk{section*.987}{Lemma\nobreakspace 8.7.1\null \nobreakspace\textup{{\textup  {(ii)}}\null }}).
Their targets are realizations of targets of active marks of $J_s^nc_s$ (\lk{section*.1008}{Definition\nobreakspace 8.7.15\null \nobreakspace\textup{{\textup  {(b)}}\null }}), so $D_{s,\epsilon},E_{s,\epsilon}\in\cF_s^0$ by \lk{lemma.8.7.12}{Lemma\nobreakspace 8.7.12\null }.
By \lk{section*.990}{Lemma\nobreakspace 8.7.1\null \nobreakspace\textup{{\textup  {(iii)}}\null }\nobreakspace\textup{{\textup  {(b)}}\null }}, the endpoint strips $(U_{s,\epsilon}^Z,P_{s,\epsilon}^Z)$ lie in $\cG_{\mathrm{real}}^0$ with $U_{s,\epsilon}^Z\in\cF_{s+1}^0\subseteq\cF_{j+1}^0$.
The collapsed values $B_{s,\epsilon}^{\mathrm{col},Z}$ are $D_{s,\epsilon}$ or $E_{s,\epsilon}$, so they lie in $\cF_s^0\subseteq\cF_j^0$.
Both diagrams in \lk{equation.8.7}{Equation\nobreakspace 8.7\null } are finite and have inert target transitions.
By \lk{section*.992}{Lemma\nobreakspace 8.7.1\null \nobreakspace\textup{{\textup  {(iii)}}\null }\nobreakspace\textup{{\textup  {(d)}}\null }}, the pairs $(A_j^{(0)},P_j^{(0)})$ and $(B_j^{\mathrm{col}},M_j^{\mathrm{col}})$ lie in $\cG_{\mathrm{real}}^0$, with $A_j^{(0)}\in\cF_{j+1}^0$ and $B_j^{\mathrm{col}}\in\cF_j^0$.

Assume~\lk{section*.1012}{\textup{{\textup  {(i)}}\null }}--\lk{section*.1014}{\textup{{\textup  {(iii)}}\null }} through level $r-1$ ($1\leq r<i$).
For every $r<j\leq i$, we have $r+2\leq j+1\leq k\leq n$; since $A_r^{(r-1)}\in\Free_{r+1}$, we obtain $\Gamma_{r+1}(A_r^{(r-1)})\in\Free_{r+2}\hookrightarrow\Free_{j+1}$.
In \lk{equation.8.8}{Equation\nobreakspace 8.8\null }, the leg $A_r^{(r-1)}\inertto A_j^{(r-1)}$ is inert by induction and $\overline{j}_+\colon A_r^{(r-1)}\inertto\Gamma_{r+1}(A_r^{(r-1)})$ is inert by \lk{section*.953}{Proposition\nobreakspace 8.6.8\null \nobreakspace\textup{{\textup  {(iii)}}\null }}.
Hence \lk{equation.8.8}{Equation\nobreakspace 8.8\null } is a pushout of inert maps in $\Catn{j+1}$.
By \lk{theorem.2.6.2}{Theorem\nobreakspace 2.6.2\null } and \lk{lemma.2.1.7}{Lemma\nobreakspace 2.1.7\null }, it coincides with a computad pushout in $\Free_{j+1}$ with inert pushout legs.
By the induction hypothesis, $A_r^{(r-1)}\in\cF_{r+1}^0$ and $A_j^{(r-1)}\in\cF_{j+1}^0$.
Since $r+1<n$, \lk{section*.991}{Lemma\nobreakspace 8.7.1\null \nobreakspace\textup{{\textup  {(iii)}}\null }\nobreakspace\textup{{\textup  {(c)}}\null }} places the cancellation of $(A_r^{(r-1)},P_r^{(r-1)})$ in $\cG_{\mathrm{real}}^0$, with $\Gamma_{r+1}(A_r^{(r-1)})\in\cF_{r+2}^0\subseteq\cF_{j+1}^0$.
All three targets of the span in \lk{equation.8.8}{Equation\nobreakspace 8.8\null } thus lie in $\cF_{j+1}^0$, so $(A_j^{(r)},P_j^{(r)})\in\cG_{\mathrm{real}}^0$ and $A_j^{(r)}\in\cF_{j+1}^0$ by \lk{section*.992}{Lemma\nobreakspace 8.7.1\null \nobreakspace\textup{{\textup  {(iii)}}\null }\nobreakspace\textup{{\textup  {(d)}}\null }}.
This proves~\lk{section*.1012}{\textup{{\textup  {(i)}}\null }}.
For $r<j'<j$, the transition map $A_{j'}^{(r)}\to A_j^{(r)}$ is induced on pushouts by the inert map $A_{j'}^{(r-1)}\inertto A_j^{(r-1)}$ and $\id_{\Gamma_{r+1}(A_r^{(r-1)})}$, so it realizes a computad map and is inert (\lk{theorem.2.6.2}{Theorem\nobreakspace 2.6.2\null }); all remaining maps of~\lk{section*.1013}{\textup{{\textup  {(ii)}}\null }} are composites of inert maps.
For~\lk{section*.1014}{\textup{{\textup  {(iii)}}\null }}, the inductive collapse $(A_r^{(r-1)},P_r^{(r-1)})\to(B_r^{\mathrm{col}},M_r^{\mathrm{col}})$ has target $B_r^{\mathrm{col}}\in\Free_r=\Free_{(r+1)-1}$.
By \lk{section*.984}{Lemma\nobreakspace 8.6.22\null \nobreakspace\textup{{\textup  {(ii)}}\null }} at $m=r+1\geq2$, it extends naturally to $(\Gamma_{r+1}(A_r^{(r-1)}),\Gamma_{r+1}(P_r^{(r-1)}))\to(B_r^{\mathrm{col}},M_r^{\mathrm{col}})$.
Composing with $(B_r^{\mathrm{col}},M_r^{\mathrm{col}})\to(B_j^{\mathrm{col}},M_j^{\mathrm{col}})$ matches the inductive collapse of $(A_j^{(r-1)},P_j^{(r-1)})$ along $(A_r^{(r-1)},P_r^{(r-1)})$.
This induces $(A_j^{(r)},P_j^{(r)})\to(B_j^{\mathrm{col}},M_j^{\mathrm{col}})$ and the label $P_j^{(r)}\to F$ obtained by postcomposing with $M_j^{\mathrm{col}}\to F$.

Finally,~\lk{section*.1015}{\textup{{\textup  {(iv)}}\null }} holds because every colimit in \lk{equation.8.7}{Equation\nobreakspace 8.7\null } and~\lk{equation.8.8}{Equation\nobreakspace 8.8\null } is formed in $\Catn{j+1}$ and $\mathsf{Aug}_{\mathrm{real}}(\Mol_n^+)$, $\Free_{j+1}\hookrightarrow\Catn{j+1}$ is full (\lk{definition.2.1.5}{Definition\nobreakspace 2.1.5\null }), and both \lk{section*.981}{Proposition\nobreakspace 8.6.21\null \nobreakspace\textup{{\textup  {(iv)}}\null }} and \lk{lemma.8.6.22}{Lemma\nobreakspace 8.6.22\null } are functorial on arbitrary morphisms of free categories and realized presentations.
\end{proof}

\needspace{6\baselineskip}
\subsection[Hom composition and left cylinders]{Hom composition, lax path calculus, and left-handed cylinders}
\label{subsec:amb-whole-diagram-coherence}

We now assemble the higher-categorical calculus required to normalize maps of left Gray cylinders inside an arbitrary target in $\Catn{\omega}$.

\needspace{10\baselineskip}
\begin{lemma}[Coherent hom composition and outer whiskerings]
\label{lem:amb-hom-composition}
Let $H\in\Catn{\omega}$ (\lk{proposition.4.3.6}{Proposition\nobreakspace 4.3.6\null }).
\begin{enumerate}[label=\textup{(\roman*)}]
  \item\ilb{item:amb-hom-composition-mu}
  For every $k\geq0$ and every tuple of objects $x_0,\ldots,x_k\in H$, there is a functor in $\Catn{\omega}$,
  \[
    \mu_{x_0,\ldots,x_k}\colon
    \Hom_H(x_{k-1},x_k)\times\cdots\times\Hom_H(x_0,x_1)
    \longrightarrow\Hom_H(x_0,x_k),
  \]
  which selects $1_{x_0}\in\Hom_H(x_0,x_0)$ when $k=0$, is natural in $H$, is coherently associative and unital under the simplicial identities of $\Delta^{\op}$, and agrees on $H\in\Catn{m+1}\hookrightarrow\Catn{\omega}$ with the Segal spine composition of $N_{m+1}H$ (\lk{lemma.4.1.2}{Lemma\nobreakspace 4.1.2\null }).
  We write $v\circ u=\mu_{x_0,x_1,x_2}(v,u)$ or $vu$.
  \item\ilb{item:amb-hom-composition-cartesian}
  For objects $x,y,z\in H$ and every $1$-morphism $\alpha\colon c_1\to\Hom_H(x,y)$ from $u$ to $v$, the composite
  \begin{equations*}[rL]
    \theta_\alpha\colon
    c_1\times\Hom_H(y,z)
    &\xrightarrow{\ \alpha\times\id\ }
    \Hom_H(x,y)\times\Hom_H(y,z)\\
    &\xrightarrow{\ \operatorname{swap}\ }
    \Hom_H(y,z)\times\Hom_H(x,y)
    \xrightarrow{\ \mu_{x,y,z}\ }
    \Hom_H(x,z)
  \end{equations*}
  is a cartesian natural transformation from $(w\mapsto wu)$ to $(w\mapsto wv)$ (and to $\id_{\Hom_H(y,z)}$ when $x=y$ and $v=1_y$ via the Segal right-unit equivalence), naturally in $(H,x,y,z,\alpha)$.
  \item\ilb{item:amb-hom-composition-whiskerings}
  For every $m\geq0$, every gaunt $Z\in\Gaunt_m$, every $H\in\Catn{\omega}$, every bipointed $S\colon\Sigma Z\to H$ from $x$ to $x'$ (with transpose $S'\colon Z\to\Hom_H(x,x')$), and arrows $a\colon y\to x$ and $b\colon x'\to z$, the suspension adjoints of $(a\vee S)\circ w^-_Z$ and $(S\vee b)\circ w^+_Z$ (\lk{notation.4.3.35}{Notation\nobreakspace 4.3.35\null }) identify naturally in $(Z,H,a,b,S)$ with the composites $S'\circ a\colon Z\to\Hom_H(y,x')$ and $b\circ S'\colon Z\to\Hom_H(x,z)$ formed via $\mu$.
  In particular, the retractions $\mathrm{ret}^-_Z\colon c_1\vee\Sigma Z\to\Sigma Z$ and $\mathrm{ret}^+_Z\colon\Sigma Z\vee c_1\to\Sigma Z$ collapsing $c_1$ to $c_0$ satisfy $\mathrm{ret}^-_Z\circ w^-_Z=\id_{\Sigma Z}$ and $\mathrm{ret}^+_Z\circ w^+_Z=\id_{\Sigma Z}$ naturally in $Z\in\Gaunt_m$.
\end{enumerate}
\end{lemma}
\begin{proof}[prf:amb-hom-composition]
\emph{Assertion~\lk{section*.1017}{\textup{{\textup  {(i)}}\null }}.}
Fix $m\geq0$ and $K\in\Catn{m+1}$.
By \lk{definition.1.1.13}{Definition\nobreakspace 1.1.13\null }, \lk{theorem.A.3.6}{Theorem\nobreakspace A.3.6\null }, and \lk{lemma.4.1.2}{Lemma\nobreakspace 4.1.2\null }, $X_\bullet=N_{m+1}K\in\Fun(\Delta^{\op},\Catn{m})$ is a Segal object with $X_0\in\Spa$ and $\Hom_K(x,y)=\fib_{(x,y)}((d_1,d_0)\colon X_1\to X_0\times X_0)$.
For $k\geq1$, the Segal spine equivalence identifies the fibre of $X_k\to X_0^{k+1}$ over $(x_0,\ldots,x_k)$ with $\prod_{r=1}^k\Hom_K(x_{r-1},x_r)$ (reversing factor order to match functional composition order).
Applying the long-edge face map $(d_1)^{\mathrm{long}}\colon X_k\to X_1$ (dual to $\{0,k\}\colon[1]\to[k]$) on fibres over $(x_0,\ldots,x_k)$ defines $\mu_{x_0,\ldots,x_k}^K$ in $\Catn{m}$, while $s_0\colon X_0\to X_1$ at $k=0$ selects $1_{x_0}$.
Simplicial identities in $\Delta^{\op}$ yield coherent associativity and unitality, natural in $K\in\Catn{m+1}$.

Now let $H\in\Catn{\omega}$ with right truncations $\tau_{m+1}H\in\Catn{m+1}$ ($i_{m+1}\dashv\tau_{m+1}$, \lk{proposition.4.3.6}{Proposition\nobreakspace 4.3.6\null }).
Since $i_{m+1}\circ\Sigma\simeq\Sigma\circ i_m$ (\lk{lemma.4.3.7}{Lemma\nobreakspace 4.3.7\null }), adjunction gives $\Hom_{\tau_{m+1}H}(x,y)\simeq\tau_m\Hom_H(x,y)$ and $(\tau_{m+2}H)_{\leq m+1}\simeq\tau_{m+1}H$.
Under $N_{m+2}$, right truncation $(-)_{\leq m+1}$ is evaluation at $[0]$ in coordinate $m+2$ (\lk{section*.54}{Proposition\nobreakspace 1.1.24\null \nobreakspace\textup{{\textup  {(i)}}\null }}), which commutes with all Segal face and spine maps in coordinate~$1$; hence $(\mu^{\tau_{m+2}H})_{\leq m}\simeq\mu^{\tau_{m+1}H}$.
Because $\tau_m$ and the reflective embedding $N_\Theta\colon\Catn{\omega}\hookrightarrow\PSh(\Theta)$ (\lk{proposition.4.3.6}{Proposition\nobreakspace 4.3.6\null }) are right adjoints, they preserve finite products, and $\Theta\simeq\colim_{m\geq0}\Theta_m$ identifies $\PSh(\Theta)\simeq\lim_{m\geq0}\PSh(\Theta_m)$ along $\Theta_m\hookrightarrow\Theta$.
The compatible family $(\mu^{\tau_{m+1}H})_{m\geq0}$ therefore assembles coherently in $\lim_{m\geq0}\PSh(\Theta_m)\simeq\PSh(\Theta)$ into a functor $\mu_{x_0,\ldots,x_k}$ in $\Catn{\omega}$ with the stated associativity, unitality, naturality in $H$, and agreement with $\mu^K$ on $K\in\Catn{m+1}\hookrightarrow\Catn{\omega}$.

\emph{Assertion~\lk{section*.1018}{\textup{{\textup  {(ii)}}\null }}.}
The displayed formula defines $\theta_\alpha$ naturally in $(H,x,y,z,\alpha)$.
Its restrictions to $\{0\}$ and $\{1\}$ are $\mu_{x,y,z}(-,u)$ and $\mu_{x,y,z}(-,v)$; when $x=y$ and $v=1_y$, the simplicial identity $d_1 s_0=\id$ identifies $\mu_{y,y,z}(-,1_y)\simeq\id_{\Hom_H(y,z)}$.

\emph{Assertion~\lk{section*.1019}{\textup{{\textup  {(iii)}}\null }}.}
For every $W\in\Catn{m}$, let $e_1\in\Hom_{c_1\vee\Sigma W}(0,1)$ and $e_2\in\Hom_{\Sigma W\vee c_1}(1,2)$ denote the $c_1$-edges, and let $\eta_W\colon W\to\Hom_{c_1\vee\Sigma W}(1,2)$ and $\eta'_W\colon W\to\Hom_{\Sigma W\vee c_1}(0,1)$ be the bipointed transposes of the $\Sigma W$-summand inclusions.
Define natural transformations $\mu^-_W\colon\Sigma W\to c_1\vee\Sigma W$ and $\mu^+_W\colon\Sigma W\to\Sigma W\vee c_1$ in $\Fun(\Catn{m},(\Catn{m+1})_{\partial c_1/})$ as the bipointed transposes of $\mu_{0,1,2}(\eta_W(-),e_1)$ and $\mu_{0,1,2}(e_2,\eta'_W(-))$.
On every globe $W=c_r$ ($0\leq r\leq m$), in $c_1\vee\Sigma c_r=c_1\amalg_{c_0}c_{r+1}$, applying $s_0$ $r$ times to $e_1$ identifies the pair $(e_1,\eta_{c_r}(\id_{c_r}))$ in $(N_{m+1}(c_1\vee\Sigma c_r))_{2,1^r,0^{m-r}}$ with $(\walkingid^r\amalg_{c_0}\id_{c_{r+1}})\colon c_{r+1}\amalg_{c_0}c_{r+1}\to c_1\amalg_{c_0}c_{r+1}$ (\lk{lemma.1.1.23}{Lemma\nobreakspace 1.1.23\null }).
Applying $d_1$ in coordinate~$1$ is precomposition with $\nabla_{0,r+1}$ (\lk{lemma.1.1.23}{Lemma\nobreakspace 1.1.23\null }), so \lk{notation.4.3.35}{Notation\nobreakspace 4.3.35\null } gives
\[
  \mu^-_{c_r}=(\walkingid^r\amalg_{c_0}\id_{c_{r+1}})\circ\nabla_{0,r+1}=w^-_{c_r}.
\]
In the mirror spine $\Sigma c_r\vee c_1=c_{r+1}\amalg_{c_0}c_1$, applying $s_0$ $r$ times to $e_2$ and taking $d_1$ yields
\[
  \mu^+_{c_r}=(\id_{c_{r+1}}\amalg_{c_0}\walkingid^r)\circ\nabla_{0,r+1}=w^+_{c_r}.
\]

Now fix $Z\in\Gaunt_m$.
By \lk{section*.945}{Lemma\nobreakspace 8.6.5\null \nobreakspace\textup{{\textup  {(ii)}}\null }} and \lk{theorem.A.3.10}{Theorem\nobreakspace A.3.10\null }, $c_1\vee\Sigma Z$ and $\Sigma Z\vee c_1$ lie in $\Gaunt_{m+1}$ and are therefore $0$-truncated in $\Catn{m+1}$.
Let $\cC_Z\hookrightarrow\Catn{m}$ be the full subcategory of objects $W$ such that for every morphism $f\colon W\to Z$, we have $(\id_{c_1}\vee\Sigma f)\circ\mu^-_W=(\id_{c_1}\vee\Sigma f)\circ w^-_W$ in the discrete set $\Map_{\partial c_1/}(\Sigma W,c_1\vee\Sigma Z)$ and $(\Sigma f\vee\id_{c_1})\circ\mu^+_W=(\Sigma f\vee\id_{c_1})\circ w^+_W$ in the discrete set $\Map_{\partial c_1/}(\Sigma W,\Sigma Z\vee c_1)$.
Then $\cC_Z$ contains $c_0,\ldots,c_m$ and is closed under small colimits in $\Catn{m}$ by naturality of $\mu^\pm$ and $w^\pm$ and colimit preservation of $\Sigma$ (\lk{lemma.4.3.7}{Lemma\nobreakspace 4.3.7\null }).
By \lk{section*.3083}{Proposition\nobreakspace A.3.21\null \nobreakspace\textup{{\textup  {(i)}}\null }}, $\cC_Z=\Catn{m}$.
Evaluating at $W=Z$ and $f=\id_Z$ yields $\mu^-_Z=w^-_Z$ and $\mu^+_Z=w^+_Z$, naturally in $Z\in\Gaunt_m$ because mapping spaces into gaunt targets are discrete.
For an arbitrary $H\in\Catn{\omega}$, since $c_1\vee\Sigma Z$ and $\Sigma Z\vee c_1$ lie in $\Catn{m+1}\hookrightarrow\Catn{\omega}$, the functors $(a\vee S)$ and $(S\vee b)$ factor uniquely through $i_{m+1}(\tau_{m+1}H)\to H$ (\lk{proposition.4.3.6}{Proposition\nobreakspace 4.3.6\null }).
Naturality of $\mu$ along $(a\vee S)$ and $(S\vee b)$ identifies the transposes of $(a\vee S)\circ w^-_Z$ and $(S\vee b)\circ w^+_Z$ with $S'\circ a$ and $b\circ S'$.
Taking $H=\Sigma Z$, $S=\id_{\Sigma Z}$, and $a=1_-$ (or $b=1_+$) via $\mathrm{ret}^\pm_Z$ gives $\mathrm{ret}^\pm_Z\circ w^\pm_Z=\id_{\Sigma Z}$ by Segal unitality in~\lk{section*.1017}{\textup{{\textup  {(i)}}\null }}.
\end{proof}

\needspace{6\baselineskip}
\begin{definition}[Lax paths and concatenation]
\label{def:amb-lax-paths}
In $\Catn{\omega}$ (\lk{proposition.A.8.7}{Proposition\nobreakspace A.8.7\null }), for $A,B\in\Catn{\omega}$, let
\[
  \pi_{A,B}=(\id_A\otimes !_B,\;!_A\otimes\id_B)\colon A\otimes B\longrightarrow A\times B
\]
be the canonical map induced by the terminal maps to the unit $c_0$.
A \emph{lax path} in $H$ parametrized by $Y$ is a functor $L\colon c_1\otimes Y\to H$ with ends $L_0=L|_{\{0\}\otimes Y}$ and $L_1=L|_{\{1\}\otimes Y}$.
For two composable lax paths $L_1,L_2\colon c_1\otimes Y\to H$ equipped with an identification $(L_1)_1\simeq(L_2)_0$, their \emph{concatenation} $L_2\cdot L_1\colon c_1\otimes Y\to H$ is the restriction along $d^1\otimes\id_Y$ of the pushout map
\[
  L_1\amalg L_2\colon[2]\otimes Y\simeq(c_1\otimes Y)\mathop{\amalg}_Y(c_1\otimes Y)\longrightarrow H.
\]
For a cartesian natural transformation $\theta\colon c_1\times H\to K$ and a functor $T\colon Y\to H$, write
\[
  \theta(T)=\theta\circ(\id_{c_1}\times T)\circ\pi_{c_1,Y}\colon c_1\otimes Y\longrightarrow K.
\]
\end{definition}

\needspace{6\baselineskip}
\begin{lemma}[Lax path calculus and lax-path interchange]
\label{lem:amb-lax-path-calculus}
In $\Catn{\omega}$, with \lk{definition.8.7.19}{Definition\nobreakspace 8.7.19\null }:
\begin{enumerate}[label=\textup{(\roman*)}]
  \item\ilb{item:amb-lax-path-calculus-assoc}
  Concatenation of lax paths is naturally associative relative to $\partial c_1\otimes Y$ (and coherently associative on $4$-fold composites), respects endpoint-relative homotopies of factors, and has constant paths $S\circ(\pi_1\otimes\id_Y)$ (induced by $\pi_1\colon[1]\to[0]$) as left and right units relative to $\partial c_1\otimes Y$.
  \item\ilb{item:amb-lax-path-calculus-dist}
  For every functor $G\colon H\to K$ and composable lax paths $L_1,L_2$ in $H$, there is a natural homotopy $G(L_2\cdot L_1)\simeq G(L_2)\cdot G(L_1)$ relative to $\partial c_1\otimes Y$.
  For every $T\colon Y\to H$ and every $2$-simplex of cartesian natural transformations $\Theta\colon[2]\times H\to K$ with faces $\theta_1=\Theta\circ(d^2\times\id_H)$, $\theta_2=\Theta\circ(d^0\times\id_H)$, and composite $\theta_2\cdot\theta_1=\Theta\circ(d^1\times\id_H)$, there is a natural homotopy
  \[
    \theta_2(T)\cdot\theta_1(T)\;\simeq\;(\theta_2\cdot\theta_1)(T)
    \qquad\textnormal{relative to }\partial c_1\otimes Y.
  \]
  \item\ilb{item:amb-lax-path-calculus-interchange}
  Let $P,Q\colon H\to K$ be functors, let $\theta\colon c_1\times H\to K$ be a cartesian natural transformation from $P$ to $Q$, and let $L\colon c_1\otimes Y\to H$ be a lax path with ends $L_0,L_1\colon Y\to H$.
  Then there is a natural homotopy relative to $\partial c_1\otimes Y$,
  \[
    \theta(L_1)\cdot P(L)\;\simeq\;Q(L)\cdot\theta(L_0),
  \]
  natural in $(Y,H,K,\theta,L)$.
\end{enumerate}
\end{lemma}
\begin{proof}[prf:amb-lax-path-calculus]
\emph{Assertion~\lk{section*.1021}{\textup{{\textup  {(i)}}\null }}.}
Since $(-)\otimes Y$ preserves pushouts (\lk{proposition.A.8.7}{Proposition\nobreakspace A.8.7\null }), $[3]\otimes Y$ is the triple pushout of $c_1\otimes Y$ along $Y$.
The simplicial identity $d^2\circ d^1=d^1\circ d^1\colon[1]\to[3]$ identifies $(L_3\cdot L_2)\cdot L_1$ and $L_3\cdot(L_2\cdot L_1)$ with the restriction of $(L_1\amalg L_2\amalg L_3)\colon[3]\otimes Y\to H$ to $\{0,3\}\otimes Y$, naturally relative to $\partial c_1\otimes Y$.
Likewise, every parenthesization of a $4$-fold composite $L_4\cdot L_3\cdot L_2\cdot L_1$ identifies naturally relative to $\partial c_1\otimes Y$ with the restriction of $(L_1\amalg L_2\amalg L_3\amalg L_4)\colon[4]\otimes Y\to H$ to $\{0,4\}\otimes Y$.
Given endpoint-relative homotopies on factors, gluing them along $Y$ yields a homotopy on $[2]\otimes Y$ and hence on $d^1\otimes Y$.
Right unitality $L\cdot(L_0\circ(\pi_1\otimes\id_Y))\simeq L$ follows from $s^0\circ d^2=\{0\}\circ\pi_1$ and $s^0\circ d^0=\id_{[1]}=s^0\circ d^1$ in $\Delta$, and left unitality $(L_1\circ(\pi_1\otimes\id_Y))\cdot L\simeq L$ follows from $s^1\circ d^2=\id_{[1]}=s^1\circ d^1$ and $s^1\circ d^0=\{1\}\circ\pi_1$.
For $S\colon Y\to H$, gluing two copies of the constant path $S\circ(\pi_1\otimes\id_Y)$ along $\id_S$ gives $S\circ(\pi_2\otimes\id_Y)$ for $\pi_2\colon[2]\to[0]$, so their concatenation is the constant path because $\pi_2\circ d^1=\pi_1$.

\emph{Assertion~\lk{section*.1022}{\textup{{\textup  {(ii)}}\null }}.}
For $G\colon H\to K$, postcomposing $L_1\amalg L_2\colon[2]\otimes Y\to H$ with $G$ restricts along $d^2,d^0$ to $G(L_1),G(L_2)$ and along $d^1$ to $G(L_2\cdot L_1)$.
Hence $G(L_2\cdot L_1)\simeq G(L_2)\cdot G(L_1)$ relative to $\partial c_1\otimes Y$.
For $\Theta\colon[2]\times H\to K$ and $T\colon Y\to H$, consider the composite
\[
  [2]\otimes Y\xrightarrow{\ \pi_{[2],Y}\ }[2]\times Y\xrightarrow{\ \id_{[2]}\times T\ }[2]\times H\xrightarrow{\ \Theta\ }K.
\]
Naturality of $\pi_{-,Y}$ along $d^2,d^0,d^1\colon[1]\to[2]$ identifies its restrictions to $d^2,d^0,d^1$ with $\theta_1(T)$, $\theta_2(T)$, and $(\theta_2\cdot\theta_1)(T)$, respectively.
Thus $\theta_2(T)\cdot\theta_1(T)\simeq(\theta_2\cdot\theta_1)(T)$ relative to $\partial c_1\otimes Y$.

\emph{Assertion~\lk{section*.1023}{\textup{{\textup  {(iii)}}\null }}.}
Define the natural map
\[
  \Phi_Y=(\pr_1\otimes !_Y,\;\pr_2\otimes\id_Y)\colon(c_1\times c_1)\otimes Y\longrightarrow c_1\times(c_1\otimes Y)
\]
and compose it with $c_1\times(c_1\otimes Y)\xrightarrow{\id_{c_1}\times L}c_1\times H\xrightarrow{\theta}K$.
In the gaunt $1$-category $c_1\times c_1$, consider the two edge paths $\gamma_A,\gamma_B\colon[2]\to c_1\times c_1$ around the square
\[
  \dg{126}{118.18645pt}{29.62491pt}{29.62491pt}
\]
Along $\gamma_A\otimes\id_Y$, the map $\Phi_Y$ restricts on $d^2$ to the inclusion $\{0\}\times(c_1\otimes Y)\to c_1\times(c_1\otimes Y)$, which composes with $\theta\circ(\id_{c_1}\times L)$ to $P(L)$.
On $d^0$ ($\id_{c_1}\times\{1\}$) it restricts to
\[
  \bigl(\id_{c_1}\otimes !_Y,\;(\{1\}\otimes\id_Y)\circ(!_{c_1}\otimes\id_Y)\bigr)
  =\bigl(\id_{c_1}\times(\{1\}\otimes\id_Y)\bigr)\circ\pi_{c_1,Y},
\]
which composes with $\theta\circ(\id_{c_1}\times L)$ to $\theta(L_1)$.
Hence the $d^1$-restriction of $\theta\circ(\id_{c_1}\times L)\circ\Phi_Y$ along $\gamma_A\otimes\id_Y$ is $\theta(L_1)\cdot P(L)$.
Along $\gamma_B\otimes\id_Y$, the same composite restricts to $\theta(L_0)$ on $d^2$ and to $Q(L)$ on $d^0$, so its $d^1$-restriction is $Q(L)\cdot\theta(L_0)$.
In the discrete space $\Map_{\partial c_1/}(c_1,c_1\times c_1)$, both $\gamma_A\circ d^1$ and $\gamma_B\circ d^1$ equal the diagonal $\diag\colon c_1\to c_1\times c_1$.
Restricting along $\diag\otimes\id_Y$ yields the asserted natural homotopy relative to $\partial c_1\otimes Y$.
\end{proof}

\begin{notation}[Globular face category]
\label{not:amb-globular-category}
Write $\mathbb{G}\to\Theta$ for the full subcategory of $\Theta^{\Inert}$ spanned by the globes $c_q$ ($q\geq0$) and globular face inclusions $\sigma_r^\epsilon$ (\lk{notation.1.1.10}{Notation\nobreakspace 1.1.10\null }, \lk{notation.5.2.1}{Notation\nobreakspace 5.2.1\null }).
\end{notation}

We next transfer the manuscript's right-cylinder pushout, two-step comparison, and crushed-cylinder lemmas to left cylinders $[m]\otimes\Sigma Y$ coherently on $\mathbb{G}$.

\needspace{6\baselineskip}
\begin{lemma}[Left-handed five-term cross and coherent two-step comparison]
\label{lem:amb-left-cross-two-step}
Use the notation of \lk{lemma.8.2.27}{Lemma\nobreakspace 8.2.27\null } and \lk{notation.8.7.21}{Notation\nobreakspace 8.7.21\null }.
\begin{enumerate}[label=\textup{(\roman*)}]
  \item\ilb{item:amb-left-cross-pushout}
  For every $Y\in\Catn{\omega}$, there is a natural pushout square in $(\Catn{\omega})_{\partial c_1/}$ (bipointed at $(0,-)$ and $(1,+)$),
  \[
    \dg{127}{161.75003pt}{29.85391pt}{29.85391pt}
  \]
  where $\operatorname{Wh}^L(Y)=(\partial c_1\otimes\Sigma Y)\amalg_{\partial c_1\otimes\partial c_1}(c_1\otimes\partial c_1)$ and
  \begin{equations*}[rL]
    \kappa_Y^L\circ\Sigma(\{0\}\otimes Y)&\simeq\bigl((\{0\}\otimes\Sigma Y)\vee(c_1\otimes\{+\})\bigr)\circ w^+_Y,\\
    \kappa_Y^L\circ\Sigma(\{1\}\otimes Y)&\simeq\bigl((c_1\otimes\{-\})\vee(\{1\}\otimes\Sigma Y)\bigr)\circ w^-_Y.
  \end{equations*}
  Consequently, for every $m\geq0$, every $Y\in\Gaunt_m$, and every $H\in\Catn{\omega}$, each lax cylinder $F\colon c_1\otimes\Sigma Y\to H$ with ends $S,T\colon\Sigma Y\to H$ and vertical edges $a\colon x\to y$ (along $c_1\otimes\{-\}$) and $b\colon x'\to z$ (along $c_1\otimes\{+\}$) induces via $\kappa_Y^L$ and $\Sigma\dashv\Hom$ a natural lax path (\emph{cross})
  \[
    \ell(F)\colon c_1\otimes Y\longrightarrow\Hom_H(x,z)
    \qquad\textnormal{from }bS'\textnormal{ to }T'a.
  \]
  \item\ilb{item:amb-left-cross-two-step}
  There is a coherent natural transformation $e^L_{c_q}\colon\Sigma([2]\otimes c_q)\to[2]\otimes\Sigma c_q$ in $\Fun(\mathbb{G},(\Catn{\omega})_{\partial c_1/})$ satisfying
  \begin{equations*}[rL]
    e_{c_q}^L\circ\Sigma(d^2\otimes c_q)&\simeq\bigl(\kappa_{c_q}^{L;0,1}\vee(\{1,2\}\otimes\{+\})\bigr)\circ w^+_{c_1\otimes c_q},\\
    e_{c_q}^L\circ\Sigma(d^0\otimes c_q)&\simeq\bigl((\{0,1\}\otimes\{-\})\vee\kappa_{c_q}^{L;1,2}\bigr)\circ w^-_{c_1\otimes c_q},
  \end{equations*}
  and $(d^1\otimes\Sigma c_q)\circ\kappa_{c_q}^L=e_{c_q}^L\circ\Sigma(d^1\otimes c_q)$ coherently on $\mathbb{G}$.
  For coherently composable lax cylinders $F_1,F_2\colon c_1\otimes\Sigma c_q\to H$ ($H\in\Catn{\omega}$) with vertical edges $(a,b)$ and $(c,d)$, their composite $F_2\cdot F_1$ satisfies
  \begin{equation}\label{eq:amb-cross-concat}
    \ell(F_2\cdot F_1)\;\simeq\;(\ell(F_2)\,a)\cdot(d\,\ell(F_1))
    \qquad\textnormal{relative to }\partial c_1\otimes c_q,
  \end{equation}
  coherently in $c_q\in\mathbb{G}$ and naturally in $(H,F_1,F_2)$.
\end{enumerate}
\end{lemma}
\begin{proof}[prf:amb-left-cross-two-step]
\emph{Assertion~\lk{section*.1025}{\textup{{\textup  {(i)}}\null }}.}
The left square and its whiskerings are those of \lk{lemma.8.2.27}{Lemma\nobreakspace 8.2.27\null }.
For $Y\in\Gaunt_m$ and $H\in\Catn{\omega}$, transposing $F\circ\kappa_Y^L\colon\Sigma(c_1\otimes Y)\to H$ under $\Sigma\dashv\Hom$ gives $\ell(F)\colon c_1\otimes Y\to\Hom_H(x,z)$, whose ends are $bS'$ and $T'a$ by \lk{section*.1019}{Lemma\nobreakspace 8.7.18\null \nobreakspace\textup{{\textup  {(iii)}}\null }}.

\emph{Assertion~\lk{section*.1026}{\textup{{\textup  {(ii)}}\null }}.}
For every $q\geq0$ we have $(c_q)^{\opd{\mathrm{odd}}}\simeq c_q$, but this identification is not the identity of $\mathbb{G}$: the duality $(-)^{\opd{\mathrm{odd}}}$ restricts on $\mathbb{G}$ to the automorphism $\omega\colon\mathbb{G}\xrightarrow{\simeq}\mathbb{G}$ that fixes every globe $c_q$ and exchanges the two faces $\sigma_r^-,\sigma_r^+\colon c_r\to c_q$ exactly when $r+1$ is odd (the $(r+1)$-cells are reversed, so their $r$-dimensional source and target are swapped), and fixes them otherwise (\lk{section*.357}{Proposition\nobreakspace 4.2.2\null \nobreakspace\textup{{\textup  {(i)}}\null }}).
Let $e_X\colon\Sigma(X\otimes[2])\to\Sigma X\otimes[2]$ be the comparison of \lk{lemma.4.3.30}{Lemma\nobreakspace 4.3.30\null } at $X=c_q^{\opd{\mathrm{odd}}}\simeq c_q$, and apply $(-)^{\opd{\mathrm{even}}}$.
This exchanges the two factors of $\Sigma X\otimes[2]$ (\lk{section*.386}{Lemma\nobreakspace 4.3.14\null \nobreakspace\textup{{\textup  {(ii)}}\null }}).
On $\Sigma(X\otimes[2])$ it acts as $(-)^{\opd{\mathrm{odd}}}$ inside the suspension (\lk{section*.385}{Lemma\nobreakspace 4.3.14\null \nobreakspace\textup{{\textup  {(i)}}\null }}) and exchanges the two factors there as well.
The result is $e_{c_q}^L\colon\Sigma([2]\otimes c_q)\to[2]\otimes\Sigma c_q$.
As a family indexed by $\mathbb{G}$, $e^L$ is therefore the transfer of $e\circ\omega$, not of $e$: its naturality square at a face $\sigma$ is the transfer of the naturality square of $e$ at $\omega(\sigma)$.
Because $\omega$ is an isomorphism of categories, bijective on faces, the naturality of $e$ for \emph{all} globular faces (\lk{lemma.4.3.30}{Lemma\nobreakspace 4.3.30\null }) still yields the naturality of $e^L$ for all globular faces; only the labelling of the faces changes.
Because $d^2\leftrightarrow d^0$ under $(-)^{\opd{\mathrm{odd}}}$ while $[2]$ is fixed outside $\Sigma$, \lk{lemma.4.3.30}{Lemma\nobreakspace 4.3.30\null } transfers to the two displayed restriction formulas.
Since $d^1$ is fixed by both dualities, \lk{proposition.4.3.31}{Proposition\nobreakspace 4.3.31\null } and \lk{lemma.4.3.30}{Lemma\nobreakspace 4.3.30\null } (the latter at the face $\omega(\sigma)$) transfer to equalities $(d^1\otimes\Sigma c_q)\circ\kappa_{c_q}^L=e_{c_q}^L\circ\Sigma(d^1\otimes c_q)$ and $e_{c_q}^L\circ\Sigma([2]\otimes\sigma)=([2]\otimes\Sigma\sigma)\circ e_{c_r}^L$ for every globular face $\sigma\colon c_r\to c_q$.
By \lk{proposition.4.3.13}{Proposition\nobreakspace 4.3.13\null }, $[2]\otimes c_{q+1}$ is $0$-truncated in $\Catn{\omega}$.
Therefore every mapping space $\Map_{\partial c_1/}(-,[2]\otimes\Sigma c_q)$ is a discrete set, so the mapping space in $\Fun(\mathbb{G},(\Catn{\omega})_{\partial c_1/})$ into $[2]\otimes\Sigma(-)$ is a limit of discrete sets, hence discrete.
Pointwise equality on generating faces therefore upgrades $e^L$ and $(d^1\otimes\Sigma c_q)\circ\kappa_{c_q}^L=e_{c_q}^L\circ\Sigma(d^1\otimes c_q)$ to coherent natural transformations in $\Fun(\mathbb{G},(\Catn{\omega})_{\partial c_1/})$.
Because $c_1\otimes c_q$ is gaunt (\lk{proposition.4.3.13}{Proposition\nobreakspace 4.3.13\null }), mapping this equation into $H$ along $F_1\amalg F_2\colon[2]\otimes\Sigma c_q\to H$ and applying \lk{section*.1019}{Lemma\nobreakspace 8.7.18\null \nobreakspace\textup{{\textup  {(iii)}}\null }} on $d^2$ and $d^0$ gives \lk{equation.8.9}{Equation\nobreakspace 8.9\null }.
\end{proof}

\begin{notation}[Crushed left cylinders]
\label{not:amb-left-crushed-cylinders}
For $0\leq m\leq2$ and finite-dimensional $X\in\Catn{\omega}$, write
\[
  q_m\colon[m]\otimes\Sigma X\longrightarrow
  \overline{\Cyl}^{(m)}(\Sigma X)=\bigl([m]\otimes\Sigma X\bigr)\mathop{\amalg}_{[m]\otimes\partial c_1}\partial c_1
\]
for the quotient that collapses $[m]$ on both poles of $\Sigma X$, and $\overline{\Cyl}$ for $\overline{\Cyl}^{(1)}$.
Write
\[
  \overline{\Cyl}(d^1)\colon\overline{\Cyl}(\Sigma X)\longrightarrow\overline{\Cyl}^{(2)}(\Sigma X),
  \qquad
  \overline{\pi}_{\mathrm{cyl}}\colon\overline{\Cyl}(\Sigma X)\longrightarrow\overline{\Cyl}^{(0)}(\Sigma X)\simeq\Sigma X
\]
for the maps induced by $d^1\colon[1]\to[2]$ and $\pi_1\colon[1]\to[0]$, and
\[
  \psi_X^L\colon\Sigma(c_1\otimes X)\xrightarrow{\ \simeq\ }\overline{\Cyl}(\Sigma X)
\]
for the equivalence $\psi_X$ of \lk{lemma.8.2.27}{Lemma\nobreakspace 8.2.27\null }.
\end{notation}

\begin{lemma}[Extended crushed left cylinders and collapse compatibility]
\label{lem:amb-left-crushed-collapse}
With \lk{notation.8.7.23}{Notation\nobreakspace 8.7.23\null } and $e_{c_q}^L$, $\kappa_{c_q}^L$ as in \lk{lemma.8.7.22}{Lemma\nobreakspace 8.7.22\null }:
\begin{enumerate}[label=\textup{(\roman*)}]
  \item\ilb{item:amb-left-crushed-two}
  For every finite-dimensional $X$, gluing two copies of $\psi_X^L$ over $[2]\simeq\{0,1\}\amalg_{\{1\}}\{1,2\}$ along $\Sigma(\{1\}\otimes X)$ defines a natural equivalence in $(\Catn{\omega})_{\partial c_1/}$,
  \[
    \psi_X^{(2),L}\colon\Sigma([2]\otimes X)\xrightarrow{\ \simeq\ }\overline{\Cyl}^{(2)}(\Sigma X),
  \]
  preserving endpoints and half-cylinder inclusions.
  For $X=c_q$ we have $q_2\circ e_{c_q}^L=\psi_{c_q}^{(2),L}$ and $\overline{\Cyl}(d^1)\circ\psi_{c_q}^L=\psi_{c_q}^{(2),L}\circ\Sigma(d^1\otimes c_q)$ coherently on $\mathbb{G}$.
  \item\ilb{item:amb-left-crushed-collapse}
  Writing $\pi_1\colon c_1\to c_0$ for the terminal map, we have
  \[
    (\pi_1\otimes\Sigma c_q)\circ\kappa_{c_q}^L=\Sigma(\pi_1\otimes c_q),
    \qquad
    \overline{\pi}_{\mathrm{cyl}}\circ\psi_{c_q}^L=\Sigma(\pi_1\otimes c_q)
  \]
  coherently in $\Fun(\mathbb{G},(\Catn{\omega})_{\partial c_1/})$.
\end{enumerate}
\end{lemma}
\begin{proof}[prf:amb-left-crushed-collapse]
\emph{Assertion~\lk{section*.1028}{\textup{{\textup  {(i)}}\null }}.}
Because $(-)\otimes X$ and $\Sigma$ preserve pushouts (\lk{proposition.A.8.7}{Proposition\nobreakspace A.8.7\null }, \lk{lemma.4.3.7}{Lemma\nobreakspace 4.3.7\null }), the decomposition $[2]\simeq\{0,1\}\amalg_{\{1\}}\{1,2\}$ yields pushout decompositions of both $\Sigma([2]\otimes X)$ and $\overline{\Cyl}^{(2)}(\Sigma X)$ along $\Sigma(\{1\}\otimes X)$.
Gluing two copies of $\psi_X^L$ along this common end produces the natural equivalence $\psi_X^{(2),L}$ preserving endpoints and half-cylinder inclusions.
The product $[2]\otimes c_q$ is gaunt (\lk{proposition.4.3.13}{Proposition\nobreakspace 4.3.13\null }) and lies in $\Catn{q+1}$ (\lk{lemma.4.3.20}{Lemma\nobreakspace 4.3.20\null }).
Hence $\overline{\Cyl}^{(2)}(\Sigma c_q)\simeq\Sigma([2]\otimes c_q)$ lies in $\Gaunt_{q+2}$ (\lk{section*.945}{Lemma\nobreakspace 8.6.5\null \nobreakspace\textup{{\textup  {(ii)}}\null }}), so it is $0$-truncated in $\Catn{q+2}$ (\lk{theorem.A.3.10}{Theorem\nobreakspace A.3.10\null }).
It is also $0$-truncated in $\Catn{\omega}$, because $i_{q+2}\colon\Catn{q+2}\hookrightarrow\Catn{\omega}$ preserves limits (\lk{proposition.4.3.6}{Proposition\nobreakspace 4.3.6\null }).
Under $q_2\colon[2]\otimes\Sigma c_q\to\overline{\Cyl}^{(2)}(\Sigma c_q)$, the outer edges $\{0,1\}\otimes\{-\}$ and $\{1,2\}\otimes\{+\}$ collapse to $\{-\}$ and $\{+\}$.
Because $c_1\otimes c_q$ is gaunt (\lk{proposition.4.3.13}{Proposition\nobreakspace 4.3.13\null }), \lk{section*.1019}{Lemma\nobreakspace 8.7.18\null \nobreakspace\textup{{\textup  {(iii)}}\null }} gives $\mathrm{ret}^\pm_{c_1\otimes c_q}\circ w^\pm_{c_1\otimes c_q}=\id_{\Sigma(c_1\otimes c_q)}$, so the restriction formulas of \lk{section*.1026}{Lemma\nobreakspace 8.7.22\null \nobreakspace\textup{{\textup  {(ii)}}\null }} show that $q_2\circ e_{c_q}^L$ agrees with $\psi_{c_q}^{(2),L}$ after precomposition with both $\Sigma(d^2\otimes c_q)$ and $\Sigma(d^0\otimes c_q)$.
Because $\Sigma([2]\otimes c_q)$ is the pushout of its two halves along $\Sigma(\{1\}\otimes c_q)$, we obtain $q_2\circ e_{c_q}^L=\psi_{c_q}^{(2),L}$ in the discrete set $\Map_{\partial c_1/}(\Sigma([2]\otimes c_q),\overline{\Cyl}^{(2)}(\Sigma c_q))$, hence coherently on $\mathbb{G}$.
Postcomposing $(d^1\otimes\Sigma c_q)\circ\kappa_{c_q}^L=e_{c_q}^L\circ\Sigma(d^1\otimes c_q)$ (\lk{section*.1026}{Lemma\nobreakspace 8.7.22\null \nobreakspace\textup{{\textup  {(ii)}}\null }}) with $q_2$ yields $\overline{\Cyl}(d^1)\circ\psi_{c_q}^L=\psi_{c_q}^{(2),L}\circ\Sigma(d^1\otimes c_q)$ coherently on $\mathbb{G}$.

\emph{Assertion~\lk{section*.1029}{\textup{{\textup  {(ii)}}\null }}.}
Because $\overline{\pi}_{\mathrm{cyl}}\circ q_1=\pi_1\otimes\Sigma c_q$ and $q_1\circ\kappa_{c_q}^L=\psi_{c_q}^L$, the two equations are equivalent.
Since $c_{q+1}=\Sigma c_q\in\Gaunt_{q+1}$ is $0$-truncated in $\Catn{\omega}$ (\lk{proposition.4.3.13}{Proposition\nobreakspace 4.3.13\null }), it suffices to prove $(\pi_1\otimes c_{q+1})\circ\kappa_{c_q}^L=\Sigma(\pi_1\otimes c_q)$ pointwise by induction on $q\geq0$.
By \lk{lemma.4.3.19}{Lemma\nobreakspace 4.3.19\null } and \lk{lemma.4.1.7}{Lemma\nobreakspace 4.1.7\null }, we have $\Sigma(c_1\otimes c_q)\simeq\Sigma\partial(c_1\otimes c_q)\amalg_{\partial c_{q+2}}c_{q+2}$.
Because $c_{q+1}\in\Gaunt_{q+1}$, every $(q+2)$-cell in $c_{q+1}$ is an identity on its $(q+1)$-boundary, so $\Map(c_{q+2},c_{q+1})\to\Map(\partial c_{q+2},c_{q+1})$ is injective.
It therefore suffices to check equality on $\Sigma\partial(c_1\otimes c_q)$, which is covered by $\Sigma(\{0\}\otimes c_q)$, $\Sigma(\{1\}\otimes c_q)$, and (when $q\geq1$) $\Sigma(c_1\otimes c_r)$ along faces $\sigma\colon c_r\to c_q$.
On $\{0\}$ and $\{1\}$, $(\pi_1\otimes c_{q+1})\circ\kappa_{c_q}^L$ collapses the $c_1$-edge on $w^\pm_{c_q}$, so \lk{section*.1019}{Lemma\nobreakspace 8.7.18\null \nobreakspace\textup{{\textup  {(iii)}}\null }} gives $\id_{c_{q+1}}=\Sigma(\pi_1\otimes c_q)|_{\Sigma(\{\epsilon\}\otimes c_q)}$.
On lower faces $\sigma\colon c_r\to c_q$, naturality of $\kappa^L$ and the induction hypothesis give agreement.
Hence $(\pi_1\otimes\Sigma c_q)\circ\kappa_{c_q}^L=\Sigma(\pi_1\otimes c_q)$ for every $q\geq0$, and discreteness of mapping spaces into $c_{q+1}$ makes it coherent in $\Fun(\mathbb{G},(\Catn{\omega})_{\partial c_1/})$.
\end{proof}

\needspace{6\baselineskip}
\subsection[Iterated ambient normalization]{One-step normalization, walking cancellations, and iterated composition}
\label{subsec:amb-normalization-composition}

\begin{construction}[One-step cylinder normalization]
\label{con:amb-one-step-normalization}
Let $m\geq0$, let $Y\in\Gaunt_m$, let $H\in\Catn{\omega}$, and let $F\colon c_1\otimes\Sigma Y\to H$ be a lax cylinder with ends $S,T\colon\Sigma Y\to H$ (with endpoints $(x,x')$ and $(y,z)$) and vertical edges $a\colon x\to y$, $b\colon x'\to z$.
Suppose given a $1$-morphism $a^*\colon y\to x$ and a $1$-morphism $C_a\colon c_1\to\Hom_H(y,y)$ from $aa^*$ to $1_y$.
Using \lk{lemma.8.7.18}{Lemma\nobreakspace 8.7.18\null }, \lk{definition.8.7.19}{Definition\nobreakspace 8.7.19\null }, and \lk{section*.1025}{Lemma\nobreakspace 8.7.22\null \nobreakspace\textup{{\textup  {(i)}}\null }}, define the \emph{conjugation functor}
\[
  \operatorname{Conj}_{a,b}\colon\Hom_H(x,x')\longrightarrow\Hom_H(y,z),
  \qquad
  \operatorname{Conj}_{a,b}(u)=b\,u\,a^*,
\]
and the \emph{normalized lax path}
\begin{equation}\label{eq:amb-one-step-norm}
  \Norm_a(F)=\theta_{C_a}(T')\cdot\bigl(\ell(F)\,a^*\bigr)
  \colon c_1\otimes Y\longrightarrow\Hom_H(y,z)
\end{equation}
from $\operatorname{Conj}_{a,b}(S')=bS'a^*$ to $T'$.
\end{construction}

\needspace{6\baselineskip}
\begin{lemma}[Properties of one-step normalization]
\label{lem:amb-local-normalization-composition}
Let $\operatorname{Conj}_{a,b}$ and $\Norm_a(F)$ be as in \lk{construction.8.7.25}{Construction\nobreakspace 8.7.25\null }.
\begin{enumerate}[label=\textup{(\roman*)}]
  \item\ilb{item:amb-local-norm-natural}
  The assignment $(Y,H,F,a^*,C_a)\mapsto\Norm_a(F)$ is natural in $Y\in\Gaunt_m$ and in every functor $\Phi\colon H\to H'$ in $\Catn{\omega}$.
  With the image reversal and cancellation cell, the comparison
  \[
    \Hom_\Phi\bigl(\Norm_a(F)\bigr)\simeq\Norm_{\Phi(a)}(\Phi\circ F)
  \]
  is relative to $\partial c_1\otimes Y$ under the endpoint identifications induced by $\Phi$.
  \item\ilb{item:amb-local-norm-constant}
  For $q\geq0$, let $E\colon\Sigma c_q\to H$ have endpoints $x,x'$.
  Equip the constant cylinder $F=E\circ(\pi_1\otimes\Sigma c_q)$, with $a=1_x$ and $b=1_{x'}$, with $a^*=1_x$ and $C_a=1_{1_x}$ under the unit identifications.
  Then $\operatorname{Conj}_{1_x,1_{x'}}\simeq\id_{\Hom_H(x,x')}$ naturally, and
  \[
    \Norm_{1_x}(F)\simeq E'\circ(\pi_1\otimes c_q)
  \]
  relative to $\partial c_1\otimes c_q$ under this identification, coherently on $\mathbb{G}$.
  \item\ilb{item:amb-local-norm-comp}
  For $q\geq0$, let $F_1,F_2\colon c_1\otimes\Sigma c_q\to H$ be coherently composable lax cylinders in $H\in\Catn{\omega}$ with ends $S,M,T\colon\Sigma c_q\to H$ from $x_i$ to $x'_i$ for $i=0,1,2$, respectively, and vertical edges $(a,b)$ and $(c,d)$.
  Suppose given reversals $a^*,c^*,(ca)^*$, cancellation cells $C_a,C_c,C_{ca}$, and paths
  \[
    h\colon(ca)^*\simeq a^*c^*,
    \qquad
    \eta\colon C_{ca}\simeq C_c\cdot(c\,C_a\,c^*),
  \]
  together with an identification of the restriction of $\eta$ to $\partial c_1$ with $((ca)h,\operatorname{const}_{1_{x_2}})$ under the Segal associativity and unit equivalences.
  Then there is a homotopy
  \begin{equation}\label{eq:amb-local-norm-comp}
    \Norm_c(F_2)\cdot\operatorname{Conj}_{c,d}\bigl(\Norm_a(F_1)\bigr)
    \;\simeq\;
    \Norm_{ca}(F_2\cdot F_1)
  \end{equation}
  relative to the endpoint paths
  \[
    \bigl(dbS'a^*c^*\xrightarrow{\ dbS'h^{-1}\ }dbS'(ca)^*,\;\operatorname{const}_{T'}\bigr).
  \]
  If the restriction of $\eta$ to $\{1\}$ is only identified with a loop $\lambda$ at $1_{x_2}$, the second endpoint path is $T'\lambda^{-1}$ under $T'1_{x_2}\simeq T'$.
  These homotopies are coherent in $c_q\in\mathbb{G}$ and natural in $H$ and the coherent input data.
\end{enumerate}
\end{lemma}
\begin{proof}[prf:amb-local-normalization-composition]
\emph{Assertion~\lk{section*.1031}{\textup{{\textup  {(i)}}\null }}.}
For $f\colon Z\to Y$ in $\Gaunt_m$, put $F_f=F\circ(\id_{c_1}\otimes\Sigma f)$.
Naturality of $\kappa^L$ and of transposition gives
\[
  \ell(\Phi\circ F_f)\simeq\Hom_\Phi\circ\ell(F)\circ(\id_{c_1}\otimes f),
\]
with endpoints the images of $b(S'\circ f)$ and $(T'\circ f)a$ under $\Hom_\Phi$ (\lk{section*.1025}{Lemma\nobreakspace 8.7.22\null \nobreakspace\textup{{\textup  {(i)}}\null }}).
The functor $\Phi$ preserves the compositions and units in $\ell(F)a^*$ and $\theta_{C_a}(T')$ (\lk{section*.1017}{Lemma\nobreakspace 8.7.18\null \nobreakspace\textup{{\textup  {(i)}}\null }}, \lk{section*.1018}{Lemma\nobreakspace 8.7.18\null \nobreakspace\textup{{\textup  {(ii)}}\null }}).
Precomposition by $\id_{c_1}\otimes f$ replaces $T'$ by $T'\circ f$ in the latter factor by naturality of $\pi_{c_1,Y}$ (\lk{definition.8.7.19}{Definition\nobreakspace 8.7.19\null }).
These identifications agree at the common end $T'aa^*$ by coherent associativity.
Gluing the factors and restricting along $d^1$ commutes with precomposition by $\id_{[2]}\otimes f$ and with postcomposition by $\Hom_\Phi$ (\lk{definition.8.7.19}{Definition\nobreakspace 8.7.19\null }, \lk{section*.1022}{Lemma\nobreakspace 8.7.20\null \nobreakspace\textup{{\textup  {(ii)}}\null }}).
Thus \lk{equation.8.10}{Equation\nobreakspace 8.10\null } gives the comparison, with the endpoint identifications induced by $\Phi$ on $bS'a^*$ and $T'$.

\emph{Assertion~\lk{section*.1032}{\textup{{\textup  {(ii)}}\null }}.}
The Segal units identify $1_{x'}u1_x$ with $u$ naturally in $u\in\Hom_H(x,x')$ (\lk{section*.1017}{Lemma\nobreakspace 8.7.18\null \nobreakspace\textup{{\textup  {(i)}}\null }}), so $\operatorname{Conj}_{1_x,1_{x'}}\simeq\id$.
Transposing the collapse identity of \lk{section*.1029}{Lemma\nobreakspace 8.7.24\null \nobreakspace\textup{{\textup  {(ii)}}\null }} after postcomposition by $E$ gives
\[
  \ell(F)\simeq E'\circ(\pi_1\otimes c_q).
\]
The same unit equivalences remove the right factor $1_x$ in $\ell(F)1_x$.
Since $1_{1_x}$ factors through $\pi_1$, the second factor $\theta_{1_{1_x}}(E')$ in traversal order is $(E'1_x)\circ(\pi_1\otimes c_q)$ (\lk{section*.1018}{Lemma\nobreakspace 8.7.18\null \nobreakspace\textup{{\textup  {(ii)}}\null }}, \lk{definition.8.7.19}{Definition\nobreakspace 8.7.19\null }).
The two unit reductions at $E'1_x1_x$ agree by \lk{section*.1017}{Lemma\nobreakspace 8.7.18\null \nobreakspace\textup{{\textup  {(i)}}\null }}.
Concatenating the two constant paths gives the constant path relative to both ends (\lk{section*.1021}{Lemma\nobreakspace 8.7.20\null \nobreakspace\textup{{\textup  {(i)}}\null }}).
The collapse identity is coherent on $\mathbb{G}$, and the remaining comparisons are natural in the parameter.

\emph{Assertion~\lk{section*.1033}{\textup{{\textup  {(iii)}}\null }}.}
Put $\ell_i=\ell(F_i)$ for $i=1,2$, and
\[
  r_0=a^*c^*,\qquad C_0=C_c\cdot(c\,C_a\,c^*).
\]
The pair $(r_0,C_0)$ is a reversal--cancellation pair for $ca$: the cell $c\,C_a\,c^*$ goes from $(ca)r_0$ to $cc^*$, and $C_c$ goes from $cc^*$ to $1_{x_2}$.
We use the coherent reassociations and units of \lk{section*.1017}{Lemma\nobreakspace 8.7.18\null \nobreakspace\textup{{\textup  {(i)}}\null }} throughout, and write $U\alpha$ for the lax path $\theta_\alpha(U)$ of \lk{definition.8.7.19}{Definition\nobreakspace 8.7.19\null }.

\emph{Step~1: the composite with the pair $(r_0,C_0)$.}
Expanding the left-hand side of \lk{equation.8.11}{Equation\nobreakspace 8.11\null } by \lk{equation.8.10}{Equation\nobreakspace 8.10\null } and by \lk{section*.1022}{Lemma\nobreakspace 8.7.20\null \nobreakspace\textup{{\textup  {(ii)}}\null }} for $w\mapsto dwc^*$ gives the $4$-fold concatenation
\begin{equation}\label{eq:amb-four-factor}
  (T'C_c)\cdot(\ell_2c^*)\cdot(dM'C_ac^*)\cdot(d\ell_1a^*c^*),
\end{equation}
where $d\,\theta_{C_a}(M')\,c^*\simeq\theta_{C_ac^*}(dM')$ by associativity applied to the cartesian transformation before restriction along $\pi_{c_1,c_q}$.
Its factors run sequentially along $dbS'a^*c^*\to dM'aa^*c^*\to dM'c^*\to T'cc^*\to T'$.
The arrow $C_ac^*\colon aa^*c^*\to c^*$ in $\Hom_H(x_2,x_1)$ induces the cartesian transformation
\[
  \theta_{C_ac^*}\colon c_1\times\Hom_H(x_1,x'_2)\longrightarrow\Hom_H(x_2,x'_2),
  \qquad
  (w\mapsto waa^*c^*)\Rightarrow(w\mapsto wc^*)
\]
(\lk{section*.1018}{Lemma\nobreakspace 8.7.18\null \nobreakspace\textup{{\textup  {(ii)}}\null }}).
Applying lax-path interchange (\lk{section*.1023}{Lemma\nobreakspace 8.7.20\null \nobreakspace\textup{{\textup  {(iii)}}\null }}) to $\theta_{C_ac^*}$ and $\ell_2$, whose ends in $\Hom_H(x_1,x'_2)$ are $dM'$ and $T'c$, gives
\[
  (\ell_2c^*)\cdot(dM'C_ac^*)\;\simeq\;(T'c\,C_ac^*)\cdot(\ell_2aa^*c^*)
\]
relative to $dM'aa^*c^*$ and $T'cc^*$.
Substitute this homotopy into \lk{equation.8.12}{Equation\nobreakspace 8.12\null } and group the factors in pairs (\lk{section*.1021}{Lemma\nobreakspace 8.7.20\null \nobreakspace\textup{{\textup  {(i)}}\null }}).
The composable pair $(c\,C_a\,c^*,C_c)$ defines $D\colon[2]\to\Hom_H(x_2,x_2)$ with long edge $C_0$ (\lk{definition.8.7.19}{Definition\nobreakspace 8.7.19\null } at $Y=c_0$).
Applying \lk{section*.1022}{Lemma\nobreakspace 8.7.20\null \nobreakspace\textup{{\textup  {(ii)}}\null }} to the cartesian simplex $(t,w)\mapsto wD(t)$ on $\Hom_H(x_2,x'_2)$ at $T'$ gives
\[
  (T'C_c)\cdot(T'c\,C_ac^*)\simeq T'C_0.
\]
For the other pair, \lk{section*.1022}{Lemma\nobreakspace 8.7.20\null \nobreakspace\textup{{\textup  {(ii)}}\null }} for $(-)r_0\colon\Hom_H(x_0,x'_2)\to\Hom_H(x_2,x'_2)$ and \lk{section*.1026}{Lemma\nobreakspace 8.7.22\null \nobreakspace\textup{{\textup  {(ii)}}\null }} give
\[
  (\ell_2aa^*c^*)\cdot(d\ell_1a^*c^*)
  \simeq\bigl((\ell_2a)\cdot(d\ell_1)\bigr)r_0
  \simeq\ell(F_2\cdot F_1)r_0.
\]
Both comparisons are relative to the ends of their pairs, and their common end is $T'(ca)r_0$.
Gluing them gives a homotopy from the left-hand side of \lk{equation.8.11}{Equation\nobreakspace 8.11\null } to $(T'C_0)\cdot(\ell(F_2\cdot F_1)r_0)$, relative to the Segal reassociation at the source and to the constant path at $T'$.

\emph{Step~2: transport with both ends tracked.}
Put $K=\Hom_H(x_2,x_2)$, and consider the homotopy pullback of spaces
\[
  \cR=\Map\bigl(c_0,\Hom_H(x_2,x_0)\bigr)\mathop{\times}_{\Map(c_0,K)}\Map(c_1,K)
\]
along $r\mapsto(ca)r$ and $C\mapsto C|_{\{0\}}$.
Write $s,t$ for evaluation at $0,1$ on $\Map(c_1,K)$.
The pullback supplies the gluing path $T'(ca)r\simeq T's(C)$, and gluing followed by restriction along $d^1$ is a map of spaces (\lk{definition.8.7.19}{Definition\nobreakspace 8.7.19\null }).
This defines a map
\[
  \cR\longrightarrow\Map(c_1\otimes c_q,\Hom_H(x_2,x'_2)),
  \qquad
  (r,C)\longmapsto(T'C)\cdot\bigl(\ell(F_2\cdot F_1)r\bigr),
\]
whose restrictions to the two ends are $(r,C)\mapsto dbS'r$ and $(r,C)\mapsto T't(C)$.
The identification of $s(\eta)$ with $(ca)h$ makes $(h,\eta)$ a path from $((ca)^*,C_{ca})$ to $(r_0,C_0)$ in $\cR$.
Its inverse induces a homotopy from the glued path of Step~1 to $\Norm_{ca}(F_2\cdot F_1)$ with endpoint paths $dbS'h^{-1}$ and $T't(\eta)^{-1}$.
A loop $t(\eta)=\lambda$ thus contributes $T'\lambda^{-1}$, and the identification of $t(\eta)$ with $\operatorname{const}_{1_{x_2}}$ makes this the constant path at $T'$ by the right unit equivalence.

Every suspension of a globe face preserves both poles, so restriction preserves the vertical edges and pulls back the same comparison of reversals and cancellation cells.
The cross comparison is coherent on $\mathbb{G}$, and all other maps and homotopies above are natural in the parameter, the target and the input data.
For $q=0$ the paths have domain $c_1\otimes c_0\simeq c_1$, and the same restrictions compute their two ends.
\end{proof}

\begin{notation}[Walking reversals and cancellation cells]
\label{not:amb-walking-cancellation}
For $m\geq1$, $A\in\Free_m$, and an $m$-cell $u\colon c_m\to A$, with $\Gamma_m=\overline{\operatorname{Cancel}}_m\colon\Free_m\to\Free_{m+1}$ (\lk{proposition.8.6.8}{Proposition\nobreakspace 8.6.8\null }), write
\[
  u^*=\Gamma_m(u)\circ\overline{j}_{-,c_m}\colon c_m\longrightarrow\Gamma_m A,
  \qquad
  C_u=\Gamma_m(u)\circ q_{c_m}\colon c_{m+1}\longrightarrow\Gamma_m A
\]
for the induced reversal $m$-cell and cancellation $(m+1)$-cell in $\Gamma_m A$.
\end{notation}

\needspace{6\baselineskip}
\begin{lemma}[Walking cancellation identities in free categories]
\label{lem:amb-walking-cancellation}
Let $m\geq1$ and $A\in\Free_m$, with \lk{notation.8.7.27}{Notation\nobreakspace 8.7.27\null }.
\begin{enumerate}[label=\textup{(\roman*)}]
  \item\ilb{item:amb-walking-cancellation-top}
  For every composable pair $(a,c)\colon c_m\amalg_{c_{m-1}}c_m\to A$ of $m$-cells in $A$, there are coherent identifications in $\Gamma_m A$,
  \[
    (c\circ_{m-1}a)^*\simeq a^*\circ_{m-1}c^*,
    \qquad
    C_{c\circ_{m-1}a}\simeq C_c\circ_m\bigl(1_c\circ_{m-1}C_a\circ_{m-1}1_{c^*}\bigr),
  \]
  relative to $\partial c_m$ and $\partial c_{m+1}$ and natural in $(A,a,c)$.
  \item\ilb{item:amb-walking-cancellation-whisker}
  For every $0\leq s\leq m-2$ and every diagram $(w_-,u,w_+)\colon\theta_{s,m}\to A$ on the globular sum $\theta_{s,m}=c_{s+1}\amalg_{c_s}c_m\amalg_{c_s}c_{s+1}\in\Theta_m$, there are coherent identifications in $\Gamma_m A$,
  \[
    (w_+\circ_s u\circ_s w_-)^*\simeq w_+\circ_s u^*\circ_s w_-,
    \qquad
    C_{w_+\circ_s u\circ_s w_-}\simeq w_+\circ_s C_u\circ_s w_-,
  \]
  relative to $\partial c_m$ and $\partial c_{m+1}$ and natural in $(A,w_-,u,w_+)$.
  \item\ilb{item:amb-walking-cancellation-id}
  For every $(m-1)$-cell $x\colon c_{m-1}\to A$ with identity $m$-cell $1_x=x\circ\walkingid\colon c_m\to A$, there are natural identifications $(1_x)^*\simeq 1_x$ and $C_{1_x}\simeq 1_{1_x}$ in $\Gamma_m A$.
  \item\ilb{item:amb-walking-cancellation-homotopy}
  Every homotopy $\gamma\colon u\simeq v$ in $\Map_{\Catn{m}}(c_m,A)$ induces under $\Gamma_m$ coherent homotopies $u^*\simeq v^*$ and $C_u\simeq C_v$ in $\Gamma_m A$ commuting with $\overline{j}_\pm$ on all lower boundary faces.
\end{enumerate}
\end{lemma}
\begin{proof}[prf:amb-walking-cancellation]
In each of~\lk{section*.1035}{\textup{{\textup  {(i)}}\null }}--\lk{section*.1037}{\textup{{\textup  {(iii)}}\null }}, the walking domain belongs to $\Theta_m$, and its image under $\Gamma_m|_{\Theta_m}=\overline{\operatorname{Cancel}}_m^{\Theta}$ lies in $\Gaunt_{m+1}$ (\lk{lemma.8.6.7}{Lemma\nobreakspace 8.6.7\null }).

\emph{Assertion~\lk{section*.1035}{\textup{{\textup  {(i)}}\null }}.}
Take $\theta_{\mathrm{comp}}=c_m\amalg_{c_{m-1}}c_m=\Sigma^{m-1}[2]\in\Theta_m$ with active composite $\nabla_{m-1,m}\colon c_m\actto\theta_{\mathrm{comp}}$.
By \lk{section*.948}{Construction\nobreakspace 8.6.6\null \nobreakspace\textup{{\textup  {(1)}}\null }} and $(m-1)$-fold suspension (\lk{section*.949}{Construction\nobreakspace 8.6.6\null \nobreakspace\textup{{\textup  {(2)}}\null }}, \lk{section*.952}{Proposition\nobreakspace 8.6.8\null \nobreakspace\textup{{\textup  {(ii)}}\null }}), $\overline{\operatorname{Cancel}}_m^{\Theta}(\nabla_{m-1,m})$ sends $\overline{j}_{-,c_m}$ to $a^*\circ_{m-1}c^*$ and $q_{c_m}$ to $C_c\circ_m(1_c\circ_{m-1}C_a\circ_{m-1}1_{c^*})$ in the gaunt category $\overline{\operatorname{Cancel}}_m^{\Theta}(\theta_{\mathrm{comp}})$.
Postcomposing with $\Gamma_m(a,c)\colon\overline{\operatorname{Cancel}}_m^{\Theta}(\theta_{\mathrm{comp}})\to\Gamma_m A$ yields~\lk{section*.1035}{\textup{{\textup  {(i)}}\null }}.

\emph{Assertion~\lk{section*.1036}{\textup{{\textup  {(ii)}}\null }}.}
Since $m-s-1\geq1$, we have $\theta_{s,m}=\Sigma^s([3;c_0,c_{m-s-1},c_0])\in\Theta_m$ (\lk{lemma.4.1.5}{Lemma\nobreakspace 4.1.5\null }).
Because $m-s\geq2$, $\overline{\operatorname{Cancel}}_{m-s}$ fixes $\Free_{m-s-1}$ (\lk{section*.951}{Proposition\nobreakspace 8.6.8\null \nobreakspace\textup{{\textup  {(i)}}\null }}), so $\overline{\operatorname{Cancel}}_{m-s}^{\Theta}(c_1)=c_1$.
By \lk{section*.949}{Construction\nobreakspace 8.6.6\null \nobreakspace\textup{{\textup  {(2)}}\null }}, we obtain the identity in $\Gaunt_{m+1}$,
\[
  \overline{\operatorname{Cancel}}_m^{\Theta}(\theta_{s,m})
  =c_{s+1}\mathop{\amalg}_{c_s}\overline{\operatorname{Cancel}}_m^{\Theta}(c_m)\mathop{\amalg}_{c_s}c_{s+1}.
\]
Let $w_{s,m}\colon c_m\actto\theta_{s,m}$ be the active whiskering map $w_+\circ_s u\circ_s w_-$.
By \lk{equation.8.3}{Equation\nobreakspace 8.3\null } (\lk{section*.952}{Proposition\nobreakspace 8.6.8\null \nobreakspace\textup{{\textup  {(ii)}}\null }}) and discreteness of mapping spaces into the gaunt target $\overline{\operatorname{Cancel}}_m^{\Theta}(\theta_{s,m})$, the functor $\overline{\operatorname{Cancel}}_m^{\Theta}(w_{s,m})$ sends $\overline{j}_{-,c_m}$ to $w_+\circ_s u^*\circ_s w_-$ and $q_{c_m}$ to $w_+\circ_s C_u\circ_s w_-$ relative to $\partial c_m$ and $\partial c_{m+1}$.
Postcomposing with $\Gamma_m(w_-,u,w_+)$ yields~\lk{section*.1036}{\textup{{\textup  {(ii)}}\null }}.

\emph{Assertion~\lk{section*.1037}{\textup{{\textup  {(iii)}}\null }}.}
We have $\overline{\operatorname{Cancel}}_m^{\Theta}(c_{m-1})=c_{m-1}\in\Gaunt_{m-1}\hookrightarrow\Gaunt_{m+1}$ (\lk{section*.952}{Proposition\nobreakspace 8.6.8\null \nobreakspace\textup{{\textup  {(ii)}}\null }}), in which every $m$-cell and $(m+1)$-cell is uniquely an identity on its $(m-1)$-boundary.
Hence $\overline{\operatorname{Cancel}}_m^{\Theta}(\walkingid)$ sends $\overline{j}_{-,c_m}$ to $\walkingid$ and $q_{c_m}$ to $\walkingid^2$, and postcomposing with $\Gamma_m(x)$ gives~\lk{section*.1037}{\textup{{\textup  {(iii)}}\null }}.

\emph{Assertion~\lk{section*.1038}{\textup{{\textup  {(iv)}}\null }}.}
Because $\Free_m\hookrightarrow\Catn{m}$ is a full subcategory (\lk{definition.2.1.5}{Definition\nobreakspace 2.1.5\null }) containing $c_m$, $\Gamma_m\colon\Free_m\to\Free_{m+1}$ acts on $\Map_{\Catn{m}}(c_m,A)$ and sends $\gamma$ to a path $\Gamma_m(\gamma)$ in $\Map_{\Catn{m+1}}(\Gamma_m c_m,\Gamma_m A)$.
Precomposing $\Gamma_m(\gamma)$ with $\overline{j}_{-,c_m}$ and $q_{c_m}$ yields coherent homotopies $u^*\simeq v^*$ and $C_u\simeq C_v$.
By naturality of $\overline{j}_\pm$ (\lk{section*.953}{Proposition\nobreakspace 8.6.8\null \nobreakspace\textup{{\textup  {(iii)}}\null }}), these homotopies commute with $\overline{j}_\pm$ on all lower boundary faces.
\end{proof}

\begin{lemma}[Iterated suspension and hom adjunction]
\label{lem:amb-iterated-homs}
For every $r\geq0$, iterating $\Sigma\dashv\Hom_{(-)}(-,+)$ (\lk{lemma.4.3.7}{Lemma\nobreakspace 4.3.7\null }, \lk{lemma.4.1.5}{Lemma\nobreakspace 4.1.5\null }) yields an adjunction
\[
  \Sigma^r\colon\Catn{\omega}\;\rightleftarrows\;(\Catn{\omega})_{\partial c_r/}\colon H_r,
\]
with $\Sigma^0=\id$, $\partial c_0=\varnothing$, $H_0=\id$, and $H_{r+1}(A;T)=\Hom_{H_r(A;T)}(T_{r,-},T_{r,+})$ for every boundary profile $T\colon\partial c_{r+1}\to A$.
\end{lemma}
\begin{proof}[prf:amb-iterated-homs]
For $r=0$, the claim is the identity adjunction.
For $r\geq0$, $\Sigma(\partial c_r)\simeq\partial c_{r+1}$ (\lk{lemma.4.1.5}{Lemma\nobreakspace 4.1.5\null }), and inducing $\Sigma\dashv\Hom_{(-)}(-,+)$ on undercategories \cite[{Corollary~4.6.8.18, \href{https://kerodon.net/tag/02R3}{Tag\nobreakspace 02R3}}]{Lur18} composes with $\Sigma^r\dashv H_r$ to give $\Sigma^{r+1}\dashv H_{r+1}$ with $H_{r+1}(A;T)=\Hom_{H_r(A;T)}(T_{r,-},T_{r,+})$.
\end{proof}

We now iterate one-step normalization through the ambient cancellation tower of \lk{construction.8.7.16}{Construction\nobreakspace 8.7.16\null }.

\needspace{6\baselineskip}
\begin{construction}[Iterated ambient normalization]
\label{con:amb-iterated-hom-normalization}
Let $(\beta_\bullet,v_\bullet,Z)$ be a marked boundary strip system of dimension $2\leq k\leq n$ ($i=k-1$) over $F\in\PSh(\Mol_n^+)$ (\lk{definition.8.7.15}{Definition\nobreakspace 8.7.15\null }) from source boundary $S$ to target boundary $T$, with ambient tower $A_j^{(r)}$ for $0\leq j\leq i$ at $r=0$ and $1\leq r<j\leq i$ otherwise (\lk{construction.8.7.16}{Construction\nobreakspace 8.7.16\null }).
For $1\leq r\leq i$, let $I_k^{\geq r}\hookrightarrow I_k$ be the full subposet on pairs $(j,\epsilon)$ with $j\geq r$, regard $j\mapsto A_j^{(r-1)}$ as a functor $I_k^{\geq r}\to\Free_k$ via $(j,\epsilon)\mapsto j$, and set $K_0=A_0^{(0)}$ and $K_{r-1}=\Gamma_r(A_{r-1}^{(r-2)})$ for $2\leq r\leq i$.
In $H_r(A;T)$ we write $T$ for the map $\partial c_r\to K_{r-1}\to A$ induced by the lower terminal marks, and likewise for $S$.
Inside an $r$-fold hom, a profile component with index $(j,\epsilon)$ denotes the transpose, with domain $c_{j-r}$, of its mark $c_j\to A$ in the indicated ambient category.
Define recursively for $r=1,\ldots,i$ a conjugation functor
\[
  \operatorname{Conj}_r\colon H_r(A;S)\longrightarrow H_r(A;T)
\]
(\lk{lemma.8.7.29}{Lemma\nobreakspace 8.7.29\null }) for every $A\in\Catn{\omega}$ receiving $K_{r-1}$, together with lax paths $F_{j,\epsilon}^{(r-1)}\colon c_1\otimes c_{j-r}\to H_r(A_j^{(r-1)};T)$ for $(j,\epsilon)\in I_k^{\geq r}$:
\begin{enumerate}[label=\textup{(\arabic*)}]
  \item\ilb{item:amb-iterated-norm-base}
  Set $\operatorname{Conj}_1=\id$.
  For every $(j,\epsilon)\in I_k^{\geq 1}$, compose the reduced-cylinder mark
  \[
    \overline{\Cyl}_j^{(m)}(c_j)
    \longrightarrow\overline{\Cyl}_j^{(m)}(D_{j,\epsilon})
    \xrightarrow{\ h_{m,J}\ }U_{j,\epsilon}^Z
    \longrightarrow A_j^{(0)}
  \]
  with $\psi_{c_{j-1}}^{(m),L}\colon\Sigma([m]\otimes c_{j-1})\xrightarrow{\simeq}\overline{\Cyl}_j^{(m)}(c_j)$ (\lk{lemma.8.2.27}{Lemma\nobreakspace 8.2.27\null }, \lk{section*.1028}{Lemma\nobreakspace 8.7.24\null \nobreakspace\textup{{\textup  {(i)}}\null }}), precompose with $\Sigma(d^1\otimes c_{j-1})$ when $m=2$, and transpose under $\Sigma\dashv H_1$ to obtain
  \[
    F_{j,\epsilon}^{(0)}\colon c_1\otimes c_{j-1}\longrightarrow H_1\bigl(A_j^{(0)};T\bigr)
  \]
  from $S_{j,\epsilon}$ to $T_{j,\epsilon}$, the transposes of the two outer marks $c_j\to U_{j,\epsilon}^Z\to A_j^{(0)}$.
  \item\ilb{item:amb-iterated-norm-step}
  For $1\leq r<i$, given $\operatorname{Conj}_r$ and $F_{j,\epsilon}^{(r-1)}$ for $(j,\epsilon)\in I_k^{\geq r}$, set
  \[
    a_{r,\epsilon}=F_{r,\epsilon}^{(r-1)}\colon\operatorname{Conj}_r(S_{r,\epsilon})\longrightarrow T_{r,\epsilon}
    \qquad\textnormal{in }H_r\bigl(A_r^{(r-1)};T\bigr).
  \]
  Inside $K_r=\Gamma_{r+1}(A_r^{(r-1)})\inertto A_j^{(r)}$ ($j>r$), the $(r+1)$-cell $a_{r,-}$ has its reversal $a_{r,-}^*$ and cancellation cell $C_{a_{r,-}}\colon a_{r,-}a_{r,-}^*\Rightarrow 1_{T_{r,-}}$ (\lk{notation.8.7.27}{Notation\nobreakspace 8.7.27\null }).
  Define the next conjugation functor on every $A\in\Catn{\omega}$ receiving $K_r$ by
  \begin{equation}\label{eq:amb-conjugation-functor}
    \operatorname{Conj}_{r+1}(u)=a_{r,+}\,\operatorname{Conj}_r(u)\,a_{r,-}^*
    \qquad\bigl(u\in H_{r+1}(A;S)\bigr),
  \end{equation}
  where $\operatorname{Conj}_r$ acts on hom categories via $H_{r+1}(A;S)=\Hom_{H_r(A;S)}(S_{r,-},S_{r,+})$.
  For every $(j,\epsilon)\in I_k^{\geq r+1}$, apply \lk{construction.8.7.25}{Construction\nobreakspace 8.7.25\null } to the image of $F_{j,\epsilon}^{(r-1)}\colon c_1\otimes\Sigma c_{j-r-1}\to H_r(A_j^{(r)};T)$ with $(a_{r,-}^*,C_{a_{r,-}})$ to set
  \begin{equation}\label{eq:amb-normalized-lax-path}
    F_{j,\epsilon}^{(r)}=\Norm_{a_{r,-}}\bigl(F_{j,\epsilon}^{(r-1)}\bigr)
    \colon c_1\otimes c_{j-r-1}\longrightarrow H_{r+1}\bigl(A_j^{(r)};T\bigr).
  \end{equation}
\end{enumerate}
At $r=i$, set $a_{i,\epsilon}=F_{i,\epsilon}^{(i-1)}\colon\operatorname{Conj}_i(S_{i,\epsilon})\to T_{i,\epsilon}$ in $H_i(A_i^{(i-1)};T)$.
\end{construction}

\begin{proposition}[Coherence and collapse of ambient normalization]
\label{prop:amb-normalization}
Let $(\beta_\bullet,v_\bullet,Z)$ be a marked boundary strip system of dimension $k\geq2$ ($i=k-1$) over $F\in\PSh(\Mol_n^+)$, with $\operatorname{Conj}_r$ and $F_{j,\epsilon}^{(r-1)}$ as in \lk{construction.8.7.30}{Construction\nobreakspace 8.7.30\null }.
\begin{enumerate}[label=\textup{(\roman*)}]
  \item\ilb{item:amb-normalization-coherent}
  At $j=0$, $S_{0,\epsilon}\simeq T_{0,\epsilon}$ in $A_0^{(0)}\simeq\partial c_1$, so $\operatorname{Conj}_r$ and $F_{j,\epsilon}^{(r-1)}$ are well defined for every $1\leq r\leq i$; moreover, the maps $F_{j,\epsilon}^{(r-1)}$ assemble into a natural transformation
  \[
    F_\bullet^{(r-1)}\colon\bigl((j,\epsilon)\mapsto c_1\otimes c_{j-r}\bigr)
    \Longrightarrow
    \bigl((j,\epsilon)\mapsto H_r(A_j^{(r-1)};T)\bigr)
  \]
  in $\Fun(I_k^{\geq r},\Catn{\omega})$ with source endpoint $\operatorname{Conj}_r(S_\bullet)$ and target endpoint $T_\bullet$, naturally in arbitrary coherent diagrams of marked boundary strip systems.
  \item\ilb{item:amb-normalization-collapse}
  Pushing the tower and initial strip marks forward along the collapse $A_j^{(r)}\to B_j^{\mathrm{col}}$ (\lk{section*.1014}{Lemma\nobreakspace 8.7.17\null \nobreakspace\textup{{\textup  {(iii)}}\null }}) naturally identifies every conjugation functor $\operatorname{Conj}_r$ with $\id$ and every $F_{j,\epsilon}^{(r-1)}$ (in particular $a_{i,\epsilon}$) with the constant lax path (identity arrow) on the collapsed boundary profile, coherently in $I_k^{\geq r}$ and naturally in strip diagrams.
\end{enumerate}
\end{proposition}
\begin{proof}[prf:amb-normalization]
\emph{Assertion~\lk{section*.1043}{\textup{{\textup  {(i)}}\null }}.}
At $j=0$, the coherent active markings of \lk{section*.1008}{Definition\nobreakspace 8.7.15\null \nobreakspace\textup{{\textup  {(b)}}\null }} give active maps $c_0\actto D_{0,\epsilon}\actto E_{0,\epsilon}$ in $\Free_0=\Spa$, which are equivalences by \lk{section*.95}{Lemma\nobreakspace 1.2.17\null \nobreakspace\textup{{\textup  {(iii)}}\null }}.
Thus $U_{0,\epsilon}^Z\simeq c_0$, $A_0^{(0)}\simeq\partial c_1$, and $S_{0,\epsilon}\simeq T_{0,\epsilon}$, so $H_1(A;S)\simeq H_1(A;T)$ for every $A$ receiving $K_0=A_0^{(0)}$.
For $2\leq r\leq i$, $K_{r-1}=\Gamma_r(A_{r-1}^{(r-2)})$ receives $K_{r-2}$ and maps inertly into $A_j^{(r-1)}$ for every $j\geq r$ (\lk{section*.1013}{Lemma\nobreakspace 8.7.17\null \nobreakspace\textup{{\textup  {(ii)}}\null }}).

We now induct on $r=1,\ldots,i$.
At $r=1$, regard $G=\rho_ng_k$ as a diagram in $\Catn{i}$ via $G(j,\epsilon)\simeq c_j$.
Applying $\overline{\Cyl}_i^{(m)}$ to the marking $G\Rightarrow D_\bullet$ and composing with the strip and colimit maps gives a natural transformation $\overline{\Cyl}_i^{(m)}(G|_{I_k^{\geq1}})\Rightarrow A_\bullet^{(0)}$ in $\Fun(I_k^{\geq1},\Catn{\omega})$.
Precomposing with the natural equivalence $\psi^{(m),L}$ (and $\Sigma(d^1\otimes-)$ when $m=2$, coherent on $\mathbb{G}$ by \lk{section*.1028}{Lemma\nobreakspace 8.7.24\null \nobreakspace\textup{{\textup  {(i)}}\null }}) and transposing across $\Sigma\dashv H_1$ in $\Fun(I_k^{\geq1},\Catn{\omega})$ yields $F_\bullet^{(0)}$ with endpoints $S_\bullet$ and $T_\bullet$.

Assume the claim at level $r$ ($1\leq r<i$).
Restricting $F_\bullet^{(r-1)}$ to $I_k^{\geq r+1}$ gives a natural transformation $c_1\otimes\Sigma c_{\bullet-r-1}\Rightarrow H_r(A_\bullet^{(r-1)};T)\to H_r(A_\bullet^{(r)};T)$ in $\Fun(I_k^{\geq r+1},\Catn{\omega})$.
Because $(r,-)$ and $(r,+)$ map to every $(j,\epsilon)\in I_k^{\geq r+1}$ via the two canonical inclusions $c_0\to\Sigma c_{j-r-1}=c_{j-r}$, the vertical edges of $F_\bullet^{(r-1)}|_{I_k^{\geq r+1}}$ are the constant pushforwards of the single pair $a_{r,-},a_{r,+}\in H_r(A_r^{(r-1)};T)$ along $A_r^{(r-1)}\inertto A_j^{(r)}$.
Every target $A_j^{(r)}$ ($j>r$) receives the same cancellation attachment $K_r=\Gamma_{r+1}(A_r^{(r-1)})\inertto A_j^{(r)}$.
This supplies a single shared pair $(a_{r,-}^*,C_{a_{r,-}})$.
By naturality of $\Norm_{a_{r,-}}$ in $Y\in\mathbb{G}$ and in target functors (\lk{section*.1031}{Lemma\nobreakspace 8.7.26\null \nobreakspace\textup{{\textup  {(i)}}\null }}), \lk{equation.8.14}{Equation\nobreakspace 8.14\null } produces a coherent natural transformation $F_\bullet^{(r)}$ in $\Fun(I_k^{\geq r+1},\Catn{\omega})$ with source endpoint $\operatorname{Conj}_{r+1}(S_\bullet)$ and target endpoint $T_\bullet$.
Every step is functorial on arbitrary coherent diagrams of marked boundary strip systems (\lk{section*.1015}{Lemma\nobreakspace 8.7.17\null \nobreakspace\textup{{\textup  {(iv)}}\null }}).

\emph{Assertion~\lk{section*.1044}{\textup{{\textup  {(ii)}}\null }}.}
We induct on $r=1,\ldots,i$ after pushing forward along the tower collapse $A_j^{(r)}\to B_j^{\mathrm{col}}$.
Let $p^{\mathrm{col}}_{j,\epsilon}\colon c_j\to B_{j,\epsilon}^{\mathrm{col},Z}\to B_j^{\mathrm{col}}$ be the mark followed by the colimit map, using $D_{j,\epsilon}$ for $\sC$ and $E_{j,\epsilon}$ otherwise.
In the $r$-fold hom, write $E^{\mathrm{col}}_{j,\epsilon}$ for its transpose $c_{j-r}\to H_r(B_j^{\mathrm{col}};T)$.
At $r=1$, by \lk{section*.1029}{Lemma\nobreakspace 8.7.24\null \nobreakspace\textup{{\textup  {(ii)}}\null }} (and, when $m=2$, \lk{section*.1028}{Lemma\nobreakspace 8.7.24\null \nobreakspace\textup{{\textup  {(i)}}\null }} and $\overline{\pi}_{\mathrm{cyl}}\circ\overline{\Cyl}(d^1)\simeq\overline{\pi}_{\mathrm{cyl}}$), the collapsed initial map $F_{j,\epsilon}^{(0)}$ identifies coherently on $I_k^{\geq1}$ with the constant lax path $E^{\mathrm{col}}_{j,\epsilon}\circ(\pi_1\otimes c_{j-1})$, while $\operatorname{Conj}_1=\id$.
Assuming the claim at level $r$, the collapsed arrows $a_{r,\pm}$ identify naturally with $1_{E^{\mathrm{col}}_{r,\pm}}$.
By \lk{section*.1037}{Lemma\nobreakspace 8.7.28\null \nobreakspace\textup{{\textup  {(iii)}}\null }}, \lk{section*.1038}{Lemma\nobreakspace 8.7.28\null \nobreakspace\textup{{\textup  {(iv)}}\null }}, and naturality of the collapse extension (\lk{section*.984}{Lemma\nobreakspace 8.6.22\null \nobreakspace\textup{{\textup  {(ii)}}\null }}), the collapsed cancellation data $(a_{r,-}^*,C_{a_{r,-}})$ identify naturally with $(1_{E^{\mathrm{col}}_{r,-}},1_{1_{E^{\mathrm{col}}_{r,-}}})$.
Applying \lk{section*.1031}{Lemma\nobreakspace 8.7.26\null \nobreakspace\textup{{\textup  {(i)}}\null }} and \lk{section*.1032}{Lemma\nobreakspace 8.7.26\null \nobreakspace\textup{{\textup  {(ii)}}\null }} identifies the collapsed $\operatorname{Conj}_{r+1}$ naturally with $\id$ and the collapsed $F_\bullet^{(r)}$ coherently on $I_k^{\geq r+1}$ with the constant lax path on $E^{\mathrm{col}}_\bullet$.
This closes the induction.
\end{proof}

We now prove the iterated composition theorem inside the common ambient configuration of a two-step strip.

\begin{proposition}[Composition of iterated ambient normalizations]
\label{prop:amb-normalization-composition}
Let $2\leq k\leq n$ with $i=k-1$, and let $(f,Z_{21})$ be a marked boundary strip system (\lk{definition.8.7.15}{Definition\nobreakspace 8.7.15\null }) with $Z_{21}\in\{\sH,\sQ\}$, consecutive profiles $S,M,T$, and halves $(f,Z_1)$ from $S$ to $M$ and $(f,Z_2)$ from $M$ to $T$ (\lk{section*.1011}{Definition\nobreakspace 8.7.15\null \nobreakspace\textup{{\textup  {(e)}}\null }}).
Push the ambient towers and normalizations of $Z_1$ and $Z_2$ forward into the ambient tower $A_\bullet^{21,(r-1)}$ of $Z_{21}$ along the functorial half maps of \lk{section*.1015}{Lemma\nobreakspace 8.7.17\null \nobreakspace\textup{{\textup  {(iv)}}\null }}.
Set $K_0=A_0^{21,(0)}$ and $K_{r-1}=\Gamma_r(A_{r-1}^{21,(r-2)})$ for $2\leq r\leq i$.
Then for every $1\leq r\leq i$:
\begin{enumerate}[label=\textup{(\roman*)}]
  \item\ilb{item:amb-norm-comp-conj}
  For every $A\in\Catn{\omega}$ receiving $K_{r-1}$, there is a natural equivalence of functors
  \[
    \delta_r\colon\operatorname{Conj}_r^{21}\xrightarrow{\ \simeq\ }\operatorname{Conj}_r^2\circ\operatorname{Conj}_r^1\colon H_r(A;S)\longrightarrow H_r(A;T).
  \]
  \item\ilb{item:amb-norm-comp-lax}
  There is a path in $\Map_{\Fun(I_k^{\geq r},\Catn{\omega})}\bigl(c_1\otimes c_{\bullet-r},\,H_r(A_\bullet^{21,(r-1)};T)\bigr)$, relative to the endpoint identifications $(\delta_r(S_\bullet),\,T_\bullet)$,
  \begin{equation}\label{eq:amb-iterated-comp}
    \gamma^{(r-1)}\colon
    F_\bullet^{21,(r-1)}\;\simeq\;
    F_\bullet^{2,(r-1)}\cdot\operatorname{Conj}_r^2\bigl(F_\bullet^{1,(r-1)}\bigr).
  \end{equation}
\end{enumerate}
In particular, at $r=i$, we obtain coherent identifications $a_{i,\epsilon}^{21}\simeq a_{i,\epsilon}^2\cdot\operatorname{Conj}_i^2(a_{i,\epsilon}^1)$ in $H_i(A_i^{21,(i-1)};T)$ relative to $(\delta_i(S_{i,\epsilon}),T_{i,\epsilon})$.
\end{proposition}
\begin{proof}[prf:amb-normalization-composition]
We construct $\delta_r$ and $\gamma^{(r-1)}$ together by induction on $r=1,\ldots,i$, using the half maps of \lk{section*.1015}{Lemma\nobreakspace 8.7.17\null \nobreakspace\textup{{\textup  {(iv)}}\null }} throughout.
For $j\geq r$, the common target $A_j^{21,(r-1)}$ receives $K_{r-1}$ (\lk{section*.1013}{Lemma\nobreakspace 8.7.17\null \nobreakspace\textup{{\textup  {(ii)}}\null }}).
The paths of each of the three systems are coherent on $I_k^{\geq r}$ (\lk{section*.1043}{Proposition\nobreakspace 8.7.31\null \nobreakspace\textup{{\textup  {(i)}}\null }}).
By \lk{section*.1031}{Lemma\nobreakspace 8.7.26\null \nobreakspace\textup{{\textup  {(i)}}\null }}, we may normalize the images of the half paths using the images of their reversals and cancellation cells.

\emph{Base case $r=1$.}
The three profiles have the same poles in $K_0$ (\lk{section*.1043}{Proposition\nobreakspace 8.7.31\null \nobreakspace\textup{{\textup  {(i)}}\null }}).
All three conjugation functors are identities, and we take $\delta_1=\id$.
For $(j,\epsilon)\in I_k^{\geq1}$, put $Y=c_{j-1}$.
By \lk{section*.860}{Lemma\nobreakspace 8.2.25\null \nobreakspace\textup{{\textup  {(iii)}}\null }} with $a=b=1$ and $X=c_j$, the two halves of $\overline{\Cyl}_j^{(2)}(c_j)$ are glued along $c_j$.
Since $\Sigma Y=c_j$, \lk{section*.1028}{Lemma\nobreakspace 8.7.24\null \nobreakspace\textup{{\textup  {(i)}}\null }} identifies this pushout with
\[
  \Sigma([2]\otimes Y)\simeq
  \Sigma(\{0,1\}\otimes Y)\mathop{\amalg}_{\Sigma(\{1\}\otimes Y)}\Sigma(\{1,2\}\otimes Y).
\]
Transposing the two-step mark under $\Sigma\dashv H_1$ before taking the long edge (\lk{section*.1041}{Construction\nobreakspace 8.7.30\null \nobreakspace\textup{{\textup  {(1)}}\null }}) gives a map
\[
  L_{j,\epsilon}\colon[2]\otimes Y\longrightarrow H_1\bigl(A_j^{21,(0)};T\bigr).
\]
Its restrictions along $d^2\otimes Y$ and $d^0\otimes Y$ are $F_{j,\epsilon}^{1,(0)}$ and $F_{j,\epsilon}^{2,(0)}$, with common restriction $M_{j,\epsilon}$ on $\{1\}\otimes Y$, because the half maps agree on the replaced middle endpoint for $\sH$ and on the unchanged middle endpoint for $\sQ$ (\lk{section*.980}{Proposition\nobreakspace 8.6.21\null \nobreakspace\textup{{\textup  {(iii)}}\null }}, \lk{section*.1008}{Definition\nobreakspace 8.7.15\null \nobreakspace\textup{{\textup  {(b)}}\null }}).
Thus \lk{definition.8.7.19}{Definition\nobreakspace 8.7.19\null } gives
\[
  F_{j,\epsilon}^{21,(0)}
  \simeq L_{j,\epsilon}\circ(d^1\otimes Y)
  \simeq F_{j,\epsilon}^{2,(0)}\cdot F_{j,\epsilon}^{1,(0)}
\]
relative to $S_{j,\epsilon}$ and $T_{j,\epsilon}$.
These restrictions commute with the globe maps by \lk{section*.1028}{Lemma\nobreakspace 8.7.24\null \nobreakspace\textup{{\textup  {(i)}}\null }} and naturality of transposition, and they define $\gamma^{(0)}$.
For $j=1$ the overlap is $c_1$ before transposition and $c_0$ afterwards.

\emph{Inductive step $r\to r+1$ ($1\leq r<i$).}
Assume~\lk{section*.1046}{\textup{{\textup  {(i)}}\null }}--\lk{section*.1047}{\textup{{\textup  {(ii)}}\null }} at level $r$, and write
\[
  m=r+1,\qquad B=A_r^{21,(r-1)},\qquad K_r=\Gamma_mB,\qquad
  P=\operatorname{Conj}_r^1,\quad R=\operatorname{Conj}_r^2,\quad Q=\operatorname{Conj}_r^{21}.
\]
Here $B\in\Free_m$ by \lk{section*.1012}{Lemma\nobreakspace 8.7.17\null \nobreakspace\textup{{\textup  {(i)}}\null }}.
We evaluate $P,R,Q$ in the indicated targets under $K_{r-1}$.
They commute with changes of target, since each step of \lk{section*.1042}{Construction\nobreakspace 8.7.30\null \nobreakspace\textup{{\textup  {(2)}}\null }} takes the induced functor on hom categories and composes with fixed cells by the natural composition $\mu$ of \lk{section*.1017}{Lemma\nobreakspace 8.7.18\null \nobreakspace\textup{{\textup  {(i)}}\null }}.

\emph{Step~1: reversal and cancellation of $R(a_{r,-}^1)$ in $K_r$.}
We first prove by induction on $1\leq s\leq r$ that for every $m$-cell $u\colon c_m\to B$ with lower boundary $M_{<s}$, there are coherent identifications in $K_r$ over the induced boundaries,
\begin{equation}\label{eq:amb-cancel-commutes-conj}
  \bigl(\operatorname{Conj}_s^2(u)\bigr)^*\simeq\operatorname{Conj}_s^2(u^*),
  \qquad
  C_{\operatorname{Conj}_s^2(u)}\simeq\operatorname{Conj}_s^2(C_u).
\end{equation}
For $s=1$, $\operatorname{Conj}_1^2=\id$ and both are identities.
Let $1\leq s<r$, assume \lk{equation.8.16}{Equation\nobreakspace 8.16\null } at $s$, and let $u$ have lower boundary $M_{<s+1}$.
Put $u^{(s)}=\operatorname{Conj}_s^2(u)$, whose $s$-faces are $\operatorname{Conj}_s^2(M_{s,\pm})$.
The whiskers $a_{s,+}^2$ and $(a_{s,-}^2)^*$ have dimension $s+1\leq r$, and they lie in $B$ because $K_s$ maps to $A_r^{21,(s)}$ and thence to $B$ (\lk{section*.1013}{Lemma\nobreakspace 8.7.17\null \nobreakspace\textup{{\textup  {(ii)}}\null }}).
By \lk{equation.8.13}{Equation\nobreakspace 8.13\null } and \lk{section*.1019}{Lemma\nobreakspace 8.7.18\null \nobreakspace\textup{{\textup  {(iii)}}\null }} (shifted by $\Sigma^s$), $\operatorname{Conj}_{s+1}^2(u)=a_{s,+}^2\circ_su^{(s)}\circ_s(a_{s,-}^2)^*$ is the image of the walking whiskering $w_{s,m}\colon c_m\actto\theta_{s,m}$ under $((a_{s,-}^2)^*,u^{(s)},a_{s,+}^2)\colon\theta_{s,m}\to B$.
Since $s\leq m-2$, \lk{section*.1036}{Lemma\nobreakspace 8.7.28\null \nobreakspace\textup{{\textup  {(ii)}}\null }} gives coherent boundary-compatible identifications in $K_r$,
\[
  \bigl(\operatorname{Conj}_{s+1}^2(u)\bigr)^*
  \simeq a_{s,+}^2\circ_s(u^{(s)})^*\circ_s(a_{s,-}^2)^*,
  \qquad
  C_{\operatorname{Conj}_{s+1}^2(u)}
  \simeq a_{s,+}^2\circ_sC_{u^{(s)}}\circ_s(a_{s,-}^2)^*.
\]
Substituting \lk{equation.8.16}{Equation\nobreakspace 8.16\null } at $s$ inside the functor $v\mapsto a_{s,+}^2\circ_sv\circ_s(a_{s,-}^2)^*$ on the $s$-fold homs proves \lk{equation.8.16}{Equation\nobreakspace 8.16\null } at $s+1$, including the boundary of the cancellation cell.

Let $\chi\colon A_r^{1,(r-1)}\to B$ be the first half map, and write $\alpha=a_{r,-}^1$ and $\beta=a_{r,+}^1$.
By \lk{notation.8.7.27}{Notation\nobreakspace 8.7.27\null }, the reversal and cancellation cell of $\chi\alpha$ are $\Gamma_m(\chi)(\alpha^*)$ and $\Gamma_m(\chi)(C_\alpha)$.
Applying $R$ in $K_r$, put
\[
  a=R(\chi\alpha),\quad b=R(\chi\beta),\qquad
  \bar a=R\bigl(\Gamma_m(\chi)(\alpha^*)\bigr),\quad
  \bar C=R\bigl(\Gamma_m(\chi)(C_\alpha)\bigr).
\]
The cells $a$ and $b$ are already defined in $B$.
Since $\chi\alpha$ has lower boundary $M_{<r}$, \lk{equation.8.16}{Equation\nobreakspace 8.16\null } at $s=r$ gives $(a^*,C_a)\simeq(\bar a,\bar C)$.
With $c=a_{r,-}^2$ and $d=a_{r,+}^2$, the pairs $(a,c)$ and $(b,d)$ compose along $R(M_{r,-})$ and $R(M_{r,+})$, respectively.
By \lk{section*.1035}{Lemma\nobreakspace 8.7.28\null \nobreakspace\textup{{\textup  {(i)}}\null }} on $(a,c)$, we obtain a comparison of pairs
\[
  \eta\colon\bigl((ca)^*,C_{ca}\bigr)\simeq\bigl(\bar a\,c^*,\;C_c\cdot(c\,\bar C\,c^*)\bigr).
\]
By the boundary clauses of the two walking identities, its cancellation component starts at the identification $ca(ca)^*\simeq c(a\bar a)c^*$ induced by its reversal component and ends at the identity of $1_{T_{r,-}}$.

\emph{Step~2: transport of the normalization data.}
Write $\widehat a=a_{r,-}^{21}$ and $\widehat b=a_{r,+}^{21}$.
At $(r,\pm)$ the parameter is $c_0$, so concatenation is composition in $H_r(B;T)$ (\lk{definition.8.7.19}{Definition\nobreakspace 8.7.19\null }, \lk{section*.1017}{Lemma\nobreakspace 8.7.18\null \nobreakspace\textup{{\textup  {(i)}}\null }}).
The two components of $\gamma^{(r-1)}$ there are paths
\[
  \gamma_-\colon\widehat a\simeq ca,\qquad\gamma_+\colon\widehat b\simeq db,
\]
over $\delta_r(S_{r,\pm})$ at the sources and constant at the targets $T_{r,\pm}$.
Transposing $\gamma_-$ gives a path in $\Map_{\Catn{m}}(c_m,B)$, which induces a path in $K_r$
\[
  \rho\colon\bigl(\widehat a^*,C_{\widehat a}\bigr)\simeq\bigl((ca)^*,C_{ca}\bigr)
\]
over the same change of minus edge (\lk{section*.1038}{Lemma\nobreakspace 8.7.28\null \nobreakspace\textup{{\textup  {(iv)}}\null }}).

Restrict to $I_k^{\geq r+1}$ and use the maps $A_j^{21,(r-1)}\to A_j^{21,(r)}\leftarrow K_r$, which agree on $B$ by \lk{construction.8.7.16}{Construction\nobreakspace 8.7.16\null }.
For $(j,\epsilon)\in I_k^{\geq r+1}$, put $q=j-r-1\geq0$ and $H=H_r(A_j^{21,(r)};T)$.
Suppressing $(j,\epsilon)$ and the tower maps, set
\[
  L_1=R\bigl(F^{1,(r-1)}\bigr),\qquad L_2=F^{2,(r-1)}.
\]
These are cylinders on $c_1\otimes\Sigma c_q$ in $H$ with successive ends $RP(S_{j,\epsilon})$, $R(M_{j,\epsilon})$, $T_{j,\epsilon}$ (\lk{section*.1043}{Proposition\nobreakspace 8.7.31\null \nobreakspace\textup{{\textup  {(i)}}\null }}).
The arrows $(r,\pm)\to(j,\epsilon)$ restrict the parameter $\Sigma c_q$ to its two poles.
Hence the input cylinder $L_2\cdot L_1$ has vertical edges $(ca,db)$, and the restrictions of $\gamma^{(r-1)}$ to those edges are the images of $\gamma_-$ and $\gamma_+$.
In particular, the minus-edge path of the cylinders is the path under $\rho$, coherently on $I_k^{\geq r+1}$.
Thus $(\gamma^{(r-1)},\rho)$ is a path of input data of \lk{construction.8.7.25}{Construction\nobreakspace 8.7.25\null }, and applying \lk{equation.8.10}{Equation\nobreakspace 8.10\null } to it gives
\[
  F^{21,(r)}\simeq\Norm_{ca}(L_2\cdot L_1),
\]
formed with the pair $((ca)^*,C_{ca})$ on the right.

\emph{Step~3: the comparison of paths and its endpoints.}
Equip $a$ with the pair $(\bar a,\bar C)$ and $c$ with $(c^*,C_c)$.
The comparison $\eta$ of Step~1 supplies the two identifications and their boundary clauses required by \lk{section*.1033}{Lemma\nobreakspace 8.7.26\null \nobreakspace\textup{{\textup  {(iii)}}\null }}.
Apply that result in reverse to $L_1,L_2$, and then \lk{section*.1031}{Lemma\nobreakspace 8.7.26\null \nobreakspace\textup{{\textup  {(i)}}\null }} in reverse to $R\colon H_r(A_j^{21,(r)};M)\to H$ on $Y=c_q$.
The latter applies because $(\bar a,\bar C)$ is the $R$-image of the transported first pair.
We obtain
\begin{equations*}[rL]
  \Norm_{ca}(L_2\cdot L_1)
  &\simeq\Norm_c(L_2)\cdot\operatorname{Conj}_{c,d}\bigl(\Norm_a(L_1)\bigr)\\
  &\simeq F^{2,(r)}\cdot\operatorname{Conj}_{c,d}\bigl(\Hom_R(F^{1,(r)})\bigr)\\
  &=F^{2,(r)}\cdot\operatorname{Conj}_{r+1}^2\bigl(F^{1,(r)}\bigr),
\end{equations*}
where the last equality is \lk{equation.8.13}{Equation\nobreakspace 8.13\null }.
Both comparisons are natural in the target and coherent on globes, including $c_0$.
The pairs and their paths come from the single attachment $K_r$, so composing with Step~2 gives the homotopy $\gamma^{(r)}$ in the mapping space of~\lk{section*.1047}{\textup{{\textup  {(ii)}}\null }} with $r$ replaced by $r+1$.

For every $A$ receiving $K_r$, push $\gamma_\pm,\rho,\eta$ into $A$, and denote the reversal components of $\rho$ and $\eta$ by $\rho_*$ and $\eta_*$.
For $u\in H_{r+1}(A;S)$, write $Q(u)$, $P(u)$ and $R(P(u))$ for the values of the induced hom functors.
Suppressing the half maps, define $\delta_{r+1}$ by the path of functors
\begin{equations*}[rL]
  \operatorname{Conj}_{r+1}^{21}(u)
  &=\widehat b\,Q(u)\,\widehat a^*\\
  &\simeq(db)\,R(P(u))\,(ca)^*\\
  &\simeq d\,\bigl(b\,R(P(u))\,\bar a\bigr)\,c^*\\
  &\simeq d\,R\bigl(\beta\,P(u)\,\alpha^*\bigr)\,c^*\\
  &=\operatorname{Conj}_{r+1}^2\bigl(\operatorname{Conj}_{r+1}^1(u)\bigr).
\end{equations*}
The first equivalence applies triple composition to $\gamma_+$, to the path on hom functors induced by $\delta_r$, and to $\rho_*$; the two inner objects vary together along $\delta_r(S_{r,+})$ and $\delta_r(S_{r,-})$ by Step~2.
The second equivalence applies $\eta_*$ and reassociates, and the third uses preservation of triple composition by $R$.
These are natural equivalences by \lk{section*.1017}{Lemma\nobreakspace 8.7.18\null \nobreakspace\textup{{\textup  {(i)}}\null }}.

The source of each normalization is the triple composite of the plus edge, the transposed source and the reversal (\lk{construction.8.7.25}{Construction\nobreakspace 8.7.25\null }).
For $A=A_j^{21,(r)}$, Step~2 on this end therefore gives the first equivalence at $S_{j,\epsilon}$, since the incoming source path is $\delta_r(S_{j,\epsilon})$ by the induction hypothesis.
The prescribed source comparison of \lk{section*.1033}{Lemma\nobreakspace 8.7.26\null \nobreakspace\textup{{\textup  {(iii)}}\null }} taken in reverse is the second equivalence, and that of \lk{section*.1031}{Lemma\nobreakspace 8.7.26\null \nobreakspace\textup{{\textup  {(i)}}\null }} taken in reverse is the third.
Evaluation here means precomposition by the transposed $S_{j,\epsilon}\colon c_q\to H_{r+1}(A;S)$, so the identification holds on all faces.
The target path is constant at $T_{j,\epsilon}$ by the induction hypothesis and the target clauses of the same comparisons.
This proves~\lk{section*.1046}{\textup{{\textup  {(i)}}\null }}--\lk{section*.1047}{\textup{{\textup  {(ii)}}\null }} at level $r+1$.
At $r=i$, evaluation at $(i,\epsilon)$ gives the asserted comparisons of $a_{i,\epsilon}$ (\lk{construction.8.7.30}{Construction\nobreakspace 8.7.30\null }).
\end{proof}

\needspace{6\baselineskip}
\subsection[Ambient transport and realization flatness]{Ambient transport, realization flatness, and the exact locus}
\label{subsec:amb-transport-flatness}

We double the top normalized ambient along its $i$-skeleton so that the reversed minus-arrow $a_{i,-}^\vee$ is available for every presheaf $F\in\PSh(\Mol_n^+)$.

\needspace{6\baselineskip}
\begin{construction}[Ambient doubling and transport]
\label{con:amb-doubling-transport}
Let $2\leq k\leq n$ with $i=k-1$, let $F\in\PSh(\Mol_n^+)$ under \lk{convention.8.7.2}{Convention\nobreakspace 8.7.2\null }, and let $Z$ be a marked boundary strip system (\lk{definition.8.7.15}{Definition\nobreakspace 8.7.15\null }) from source boundary $S$ to target boundary $T$ whose top ambient configuration is $(A_Z,P_Z)=(A_i^{(i-1)},P_i^{(i-1)})$ ($A_Z\in\cF_k^0$, $(A_Z,P_Z)\in\cG_{\mathrm{real}}^0$).
\begin{enumerate}[label=\textup{(\arabic*)}]
  \item\ilb{item:amb-doubling-transport-double}
  Write $A_{Z,\leq i}=(A_Z)_{\leq i}\in\Free_i$ for the right-adjoint $i$-truncation with inert counit $A_{Z,\leq i}\inertto A_Z$ (\lk{section*.54}{Proposition\nobreakspace 1.1.24\null \nobreakspace\textup{{\textup  {(i)}}\null }}, \lk{corollary.2.4.1}{Corollary\nobreakspace 2.4.1\null }), and set $P_{Z,\leq i}=P_Z\times_{G_{A_Z}}G_{A_{Z,\leq i}}$.
  Let $(A_Z^{\opd{k}},P_Z^{\opd{k}})$ be the $k$-reversed realized presentation of \lk{section*.966}{Lemma\nobreakspace 8.6.15\null \nobreakspace\textup{{\textup  {(v)}}\null }}.
  Using the natural equivalences $\delta\colon(A_{Z,\leq i})^{\opd{k}}\xrightarrow{\simeq}A_{Z,\leq i}$ (\lk{lemma.4.2.3}{Lemma\nobreakspace 4.2.3\null }) and $\theta_{\mathrm{dual}}\colon(-)^{\opd{k}}_{\Mol_k^+}\circ J_i^k\xrightarrow{\simeq}J_i^k$ (\lk{section*.934}{Lemma\nobreakspace 8.5.8\null \nobreakspace\textup{{\textup  {(iv)}}\null }}), form the pushouts in $\Catn{k}$ and in $\mathsf{Aug}_{\mathrm{real}}(\Mol_n^+)$,
  \begin{equation}\label{eq:amb-doubled-ambient}
    A_Z^\pm=A_Z\mathop{\amalg}_{A_{Z,\leq i}}A_Z^{\opd{k}},
    \qquad
    P_Z^\pm=P_Z\mathop{\amalg}_{P_{Z,\leq i}}P_Z^{\opd{k}}.
  \end{equation}
  \item\ilb{item:amb-doubling-transport-glue}
  Set $S_\partial=\colim_{I_k}\rho_n S_{j,\epsilon}$ and $W_{S,\partial}=\colim_{I_k}W_{S,j,\epsilon}$.
  Given an ambient probe $x=(S,(B,p,W,\lambda),\gamma)\in\widehat{\cE}_k(F)_S$, form the pushouts in $\Catn{k}$ and in $\mathsf{Aug}_{\mathrm{real}}(\Mol_n^+)$ along the boundary cocone of $x$ and the initial-endpoint map of $Z$,
  \begin{equation}\label{eq:amb-glued-probe}
    B^Z=B\mathop{\amalg}_{S_\partial}A_Z^\pm,
    \qquad
    W^Z=W\mathop{\amalg}_{W_{S,\partial}}P_Z^\pm.
  \end{equation}
  Inside $H_i(B^Z;T)$, letting $a_{i,-}^\vee\colon T_{i,-}\to\operatorname{Conj}_i(S_{i,-})$ denote the $k$-reversal of $a_{i,-}$ in the reversed summand $A_Z^{\opd{k}}\inertto A_Z^\pm\inertto B^Z$, define the transported $k$-cell
  \begin{equation}\label{eq:amb-transported-mark}
    p^Z=a_{i,+}\cdot\operatorname{Conj}_i(p)\cdot a_{i,-}^\vee\colon T_{i,-}\longrightarrow T_{i,+}
    \qquad\textnormal{in }H_i(B^Z;T),
  \end{equation}
  regarded via $\Sigma^i\dashv H_i$ as a mark $p^Z\colon c_k\to B^Z$ with boundary profile $T$.
\end{enumerate}
\end{construction}

\begin{proposition}[Ambient transport functors]
\label{prop:amb-transport}
Let $2\leq k\leq n$ with $i=k-1$, let $F\in\PSh(\Mol_n^+)$ under \lk{convention.8.7.2}{Convention\nobreakspace 8.7.2\null }, and let $(A_Z^\pm,P_Z^\pm)$ and $(B^Z,p^Z,W^Z)$ be as in \lk{construction.8.7.33}{Construction\nobreakspace 8.7.33\null } for a marked boundary strip system $Z$ from $S$ to $T$.
\begin{enumerate}[label=\textup{(\roman*)}]
  \item\ilb{item:amb-transport-double}
  $(A_Z^\pm,P_Z^\pm)$ belongs to $\cG_{\mathrm{real}}^0$ with $A_Z^\pm\in\cF_k^0$, admits a natural collapse to $(B_i^{\mathrm{col}},M_i^{\mathrm{col}})$ inducing a label $P_Z^\pm\to F$, and is functorial on arbitrary morphisms of strip data.
  \item\ilb{item:amb-transport-functor}
  Fix a strip shape $Z$, with profile functors $s_Z,t_Z$ (\lk{section*.1009}{Definition\nobreakspace 8.7.15\null \nobreakspace\textup{{\textup  {(c)}}\null }}), and form the total category of pairs
  \[
    \cP_Z(F)=\operatorname{Ar}\bigl(\cB_k(F)\bigr)\mathop{\times}_{s_Z,\,\cB_k(F),\,\widehat\partial_k}\widehat{\cE}_k(F),
  \]
  whose objects are pairs $(f,x)$ of a strip system $(f,Z)$ and an ambient probe $x$ over its initial profile $s_Z(f)$, and whose morphisms are morphisms of strip systems together with morphisms of probes covering their initial components.
  The assignment $(f,x)\mapsto\bigl(t_Z(f),(B^{Z(f)},p^{Z(f)},W^{Z(f)},\lambda^{Z(f)}),\gamma^{Z(f)}\bigr)$ defines a functor
  \[
    \cT_Z\colon\cP_Z(F)\longrightarrow\widehat{\cE}_k(F)
    \qquad\textnormal{with}\qquad
    \widehat\partial_k\circ\cT_Z=t_Z\circ\pr_1 .
  \]
  For $f\colon b\to b'$ in $\cB_k(F)$, its restriction to the fibre $\{f\}\times_{\operatorname{Ar}(\cB_k(F))}\cP_Z(F)\simeq\widehat{\cE}_k(F)_{s_Z(f)}$ is written
  \[
    \cT_{Z(f)}\colon\widehat{\cE}_k(F)_{s_Z(f)}\longrightarrow\widehat{\cE}_k(F)_{t_Z(f)}.
  \]
  Moreover, for $Z\in\{\sC,\sV,\sT\}$, the initial-endpoint collapse of $(f,Z)$ (restricting to the identity on the initial endpoint and to $V_k^{\mathrm{real}}(w_Z(f))$ on the terminal endpoint, \lk{section*.1010}{Definition\nobreakspace 8.7.15\null \nobreakspace\textup{{\textup  {(d)}}\null }}) induces a natural transformation
  \[
    \tau_Z\colon\cT_Z\Longrightarrow\pr_2
    \qquad\textnormal{in }\Fun\bigl(\cP_Z(F),\widehat{\cE}_k(F)\bigr),
  \]
  whose image under $\widehat\partial_k$ is $w_Z\circ\pr_1\colon t_Z\circ\pr_1\Rightarrow s_Z\circ\pr_1=\widehat\partial_k\circ\pr_2$, and whose component at $(f,x)$ sends the transported mark $p^{Z(f)}$ to the mark $p$ of $x$ (the \emph{mark identity}), naturally on $\cP_Z(F)$.
  \item\ilb{item:amb-transport-composition}
  Let $f\colon b\to b'$ in $\cB_k(F)$. For either two-step shape $Z_{21}\in\{\sH,\sQ\}$ with halves $Z_1,Z_2$ and consecutive profiles $S,M,T$ (\lk{section*.1011}{Definition\nobreakspace 8.7.15\null \nobreakspace\textup{{\textup  {(e)}}\null }}), there is a natural transformation
  \[
    \cT_{Z_2(f)}\circ\cT_{Z_1(f)}\Longrightarrow\cT_{Z_{21}(f)}
    \qquad\textnormal{in }\Fun\bigl(\widehat{\cE}_k(F)_S,\widehat{\cE}_k(F)_T\bigr).
  \]
  Likewise, the middle-face maps $\sC\to\sH$ and $\sT\to\sQ$ induce natural transformations $\cT_{\sC(f)}\Rightarrow\cT_{\sH(f)}$ on $\widehat{\cE}_k(F)_{b}$ and $\cT_{\sT(f)}\Rightarrow\cT_{\sQ(f)}$ on $\widehat{\cE}_k(F)_{b'}$.
\end{enumerate}
\end{proposition}
\begin{proof}[prf:amb-transport]
\emph{Assertion~\lk{section*.1051}{\textup{{\textup  {(i)}}\null }}.}
Because $A_Z\in\Free_k$, the right-adjoint $i$-truncation $A_{Z,\leq i}=(A_Z)_{\leq i}\in\Free_i$ is functorial on all morphisms of $\Catn{k}$, and its counit $A_{Z,\leq i}\inertto A_Z$ is inert (\lk{section*.54}{Proposition\nobreakspace 1.1.24\null \nobreakspace\textup{{\textup  {(i)}}\null }}, \lk{corollary.2.4.1}{Corollary\nobreakspace 2.4.1\null }).
Since $A_Z\in\cF_k^0$ (\lk{section*.1012}{Lemma\nobreakspace 8.7.17\null \nobreakspace\textup{{\textup  {(i)}}\null }}), the truncation $(A_{Z,\leq i},P_{Z,\leq i})$ lies in $\cG_{\mathrm{real}}^0$ with $A_{Z,\leq i}\in\cF_i^0$ (\lk{section*.962}{Lemma\nobreakspace 8.6.15\null \nobreakspace\textup{{\textup  {(i)}}\null }}, \lk{section*.993}{Lemma\nobreakspace 8.7.1\null \nobreakspace\textup{{\textup  {(iii)}}\null }\nobreakspace\textup{{\textup  {(e)}}\null }}).
By \lk{section*.966}{Lemma\nobreakspace 8.6.15\null \nobreakspace\textup{{\textup  {(v)}}\null }} and \lk{section*.993}{Lemma\nobreakspace 8.7.1\null \nobreakspace\textup{{\textup  {(iii)}}\null }\nobreakspace\textup{{\textup  {(e)}}\null }}, $(A_Z^{\opd{k}},P_Z^{\opd{k}})$ lies in $\cG_{\mathrm{real}}^0$ with $A_Z^{\opd{k}}\in\cF_k^0$.
By \lk{section*.965}{Lemma\nobreakspace 8.6.15\null \nobreakspace\textup{{\textup  {(iv)}}\null }}, we have $(J_i^n)_!(J_i^n)^*P_{Z,\leq i}\simeq P_{Z,\leq i}$.
Using $\delta^{-1}\colon A_{Z,\leq i}\xrightarrow{\simeq}(A_{Z,\leq i})^{\opd{k}}$ (\lk{lemma.4.2.3}{Lemma\nobreakspace 4.2.3\null }) and $(\theta_{\mathrm{dual}}^{-1})_!$ (\lk{section*.934}{Lemma\nobreakspace 8.5.8\null \nobreakspace\textup{{\textup  {(iv)}}\null }}), we obtain a natural inert inclusion
\[
  (A_{Z,\leq i},P_{Z,\leq i})
  \xrightarrow{\ \simeq\ }
  \bigl(A_{Z,\leq i}^{\opd{k}},P_{Z,\leq i}^{\opd{k}}\bigr)
  \longrightarrow
  \bigl(A_Z^{\opd{k}},P_Z^{\opd{k}}\bigr).
\]
Because both gluing legs in \lk{equation.8.17}{Equation\nobreakspace 8.17\null } are inert, the $\Catn{k}$-pushout $A_Z^\pm$ coincides with a computad pushout (\lk{theorem.2.6.2}{Theorem\nobreakspace 2.6.2\null }, \lk{lemma.2.1.7}{Lemma\nobreakspace 2.1.7\null }).
Its three targets $A_Z$, $A_{Z,\leq i}$ and $A_Z^{\opd{k}}$ lie in $\cF_k^0$, so $A_Z^\pm\in\cF_k^0$ and $P_Z^\pm\in\cG_{\mathrm{real}}^0$ (\lk{section*.962}{Lemma\nobreakspace 8.6.15\null \nobreakspace\textup{{\textup  {(i)}}\null }}, \lk{section*.992}{Lemma\nobreakspace 8.7.1\null \nobreakspace\textup{{\textup  {(iii)}}\null }\nobreakspace\textup{{\textup  {(d)}}\null }}).
Moreover, $(A_Z^\pm,P_Z^\pm)$ is functorial on arbitrary morphisms of strip data because $(-)_{\leq i}$, $(-)^{\opd{k}}$, pullbacks, and $\Catn{k}$-pushouts are functorial on all morphisms.
Since the collapse target satisfies $B_i^{\mathrm{col}}\in\Free_i$, applying $(-)^{\opd{k}}$ to the collapse $(A_Z,P_Z)\to(B_i^{\mathrm{col}},M_i^{\mathrm{col}})$ and postcomposing with $(\delta,(\theta_{\mathrm{dual}})_!)$ gives a collapse $(A_Z^{\opd{k}},P_Z^{\opd{k}})\to(B_i^{\mathrm{col}},M_i^{\mathrm{col}})$ agreeing with the original collapse on $(A_{Z,\leq i},P_{Z,\leq i})$.
Gluing produces $(A_Z^\pm,P_Z^\pm)\to(B_i^{\mathrm{col}},M_i^{\mathrm{col}})$; composing with $M_i^{\mathrm{col}}\to F$ equips $P_Z^\pm$ with a label in $F$.

\emph{Assertion~\lk{section*.1052}{\textup{{\textup  {(ii)}}\null }}.}
We first check that every value lies in $\widehat{\cE}_k(F)$, and then that the values assemble into a functor on $\cP_Z(F)$.

\emph{Objectwise.}
Because the wide subcategory $(\Free_k)^{\Inert}$ of $\Free_k$ is monic on mapping spaces and equivalent to $\Cpd_k$ (\lk{theorem.2.6.2}{Theorem\nobreakspace 2.6.2\null }), every $I_k^{\triangleright}$-cocone whose internal arrows and cocone legs are inert factors through $(\Free_k)^{\Inert}\simeq\Cpd_k$.
Therefore both $S_\partial\inertto B$ (from the ambient probe $x$) and $S_\partial\inertto A_Z^\pm$ (from the initial endpoint of $Z$, factoring through $A_{Z,\leq i}$) are inert, even when non-injective on generators.
Each $\rho_nS_{j,\epsilon}$ is the realized target of an active mark of $J_j^nc_j$, so it lies in $\cF_j^0\subseteq\cF_k^0$ (\lk{lemma.8.7.12}{Lemma\nobreakspace 8.7.12\null }).
The transitions are inert (\lk{lemma.8.7.10}{Lemma\nobreakspace 8.7.10\null }), so $S_\partial\in\cF_k^0$ by \lk{section*.992}{Lemma\nobreakspace 8.7.1\null \nobreakspace\textup{{\textup  {(iii)}}\null }\nobreakspace\textup{{\textup  {(d)}}\null }}.
Since $B$, $S_\partial$ and $A_Z^\pm$ lie in $\cF_k^0$ (\lk{definition.8.7.13}{Definition\nobreakspace 8.7.13\null },~\lk{section*.1051}{\textup{{\textup  {(i)}}\null }}), the $\Catn{k}$-pushout $B^Z=B\amalg_{S_\partial}A_Z^\pm$ is a computad pushout in $\cF_k^0$ with inert legs, and $W^Z=W\amalg_{W_{S,\partial}}P_Z^\pm\to G_{B^Z}$ belongs to $\cG_{\mathrm{real}}^0$ (\lk{section*.962}{Lemma\nobreakspace 8.6.15\null \nobreakspace\textup{{\textup  {(i)}}\null }}, \lk{section*.992}{Lemma\nobreakspace 8.7.1\null \nobreakspace\textup{{\textup  {(iii)}}\null }\nobreakspace\textup{{\textup  {(d)}}\null }}).
The label $W\to F$ and the collapse-induced label $P_Z^\pm\to F$ agree on $W_{S,\partial}$ (\lk{section*.979}{Proposition\nobreakspace 8.6.21\null \nobreakspace\textup{{\textup  {(ii)}}\null }}, \lk{section*.1014}{Lemma\nobreakspace 8.7.17\null \nobreakspace\textup{{\textup  {(iii)}}\null }}).
They therefore induce a label $\lambda^Z\colon W^Z\to F$.
The terminal endpoint of $Z$ supplies the inert cocone $\gamma^Z$ from $V_k^{\mathrm{real}}(T)$ to $(A_Z^\pm,P_Z^\pm)\to(B^Z,W^Z)$.
Because $A_Z$ and $A_Z^{\opd{k}}$ share their $i$-skeleton $A_{Z,\leq i}$, all three factors in \lk{equation.8.19}{Equation\nobreakspace 8.19\null } compose in $H_i(B^Z;T)$ with target profile $T$, so $p^Z\colon c_k\to B^Z$ satisfies the marked-boundary identification of \lk{definition.8.7.13}{Definition\nobreakspace 8.7.13\null }.

\emph{Functoriality on $\cP_Z(F)$.}
Write $\sigma\colon\cB_k(F)\to\mathsf{Aug}_{\mathrm{real}}(\Mol_n^+)$ for the boundary gluing $b\mapsto(S_\partial,W_{S,\partial})=\colim_{I_k}V_k^{\mathrm{real}}(b)$; it is a functor because $V_k^{\mathrm{real}}$ and $\colim_{I_k}$ are.
Colimits in $\mathsf{Aug}_{\mathrm{real}}(\Mol_n^+)$ and its extension over $\Catn{n}$ are computed componentwise (an augmentation $W\to G_B$ glues along $\colim W\to\colim G_{B_z}\to G_{\colim B_z}$), and choosing pushouts is a functor on the full subcategory of spans admitting them (left Kan extension along $\Lambda_0^2\hookrightarrow(\Lambda_0^2)^{\triangleright}$).
We now list the data of $\cT_Z$ as functors and natural transformations on $\cP_Z(F)$.
\begin{enumerate}[label=\textup{(\alph*)}]
  \item By \lk{section*.1015}{Lemma\nobreakspace 8.7.17\null \nobreakspace\textup{{\textup  {(iv)}}\null }}, \lk{section*.1043}{Proposition\nobreakspace 8.7.31\null \nobreakspace\textup{{\textup  {(i)}}\null }}, and~\lk{section*.1051}{\textup{{\textup  {(i)}}\null }}, the doubled ambient $(A_Z^\pm,P_Z^\pm)$, its initial- and terminal-endpoint maps $\sigma(s_Z(f))\to(A_Z^\pm,P_Z^\pm)\leftarrow\sigma(t_Z(f))$, and its collapse are functors and natural transformations on $\operatorname{Ar}(\cB_k(F))$; we pull them back along $\pr_1\colon\cP_Z(F)\to\operatorname{Ar}(\cB_k(F))$.
  \item Since $\widehat{\cE}_k(F)$ is a full subcategory of the comma category $(V_k^{\mathrm{real}}\downarrow\const_k^{\mathrm{mk}})$, the probe $x=(s_Z(f),\allowbreak(B,p,W,\lambda),\allowbreak\gamma)$ supplies functors $(f,x)\mapsto(B,W,\lambda)$ and $(f,x)\mapsto(p\colon c_k\to B)$ on $\cP_Z(F)$.
  The adjoint of the cocone $\gamma$ after forgetting markings is the natural transformation
  \[
    \sigma\circ s_Z\circ\pr_1\xrightarrow{\ \colim_{I_k}\gamma\ }\colim_{I_k}\const(B,W)\xrightarrow{\ \varepsilon\ }(B,W),
  \]
  where $\varepsilon$ is the counit of $\colim_{I_k}\dashv\const$.
  The identification $\widehat\partial_k\circ\pr_2=s_Z\circ\pr_1$ is the defining square of the fibre product $\cP_Z(F)$.
  \item By~(a) and~(b), $(f,x)\mapsto\bigl((B,W)\leftarrow\sigma(s_Z(f))\to(A_Z^\pm,P_Z^\pm)\bigr)$ is a functor from $\cP_Z(F)$ to spans, so $(B^Z,W^Z)$ and its two legs are a functor and natural transformations on $\cP_Z(F)$; so are the induced label $\lambda^Z$ and the terminal cocone $\gamma^Z$, which is the composite $V_k^{\mathrm{real}}(t_Z(f))\to(A_Z^\pm,P_Z^\pm)\to(B^Z,W^Z)$.
  \item For $1\leq r\leq i$, let $\mathcal{U}_r$ be the category of pairs $(f,\,K_{r-1}(f)\to A)$ with $f\in\operatorname{Ar}(\cB_k(F))$ and $A\in\Catn{\omega}$ under the shared cancellation attachment $K_{r-1}(f)$ of \lk{construction.8.7.30}{Construction\nobreakspace 8.7.30\null }.
  The functors $H_r(A;S)$ and $H_r(A;T)$ (\lk{lemma.8.7.29}{Lemma\nobreakspace 8.7.29\null }) are functors on $\mathcal{U}_r$, because $H_r$ is a right adjoint on $(\Catn{\omega})_{\partial c_r/}$ and the lower profiles $S_{<r},T_{<r}\colon\partial c_r\to A$ factor naturally through $K_{r-1}(f)$: both endpoints of every strip $U_{s,\epsilon}^Z$ with $s\leq r-1$ lie in $A_{r-1}^{(0)}$, which maps to $K_{r-1}(f)$ (\lk{section*.1013}{Lemma\nobreakspace 8.7.17\null \nobreakspace\textup{{\textup  {(ii)}}\null }}).
  We claim that $\operatorname{Conj}_r$ is a natural transformation $H_r(-;S)\Rightarrow H_r(-;T)$ of functors on $\mathcal{U}_r$, by induction on $r$.
  For $r=1$, $\operatorname{Conj}_1=\id$.
  If the claim holds for $r$, then \lk{equation.8.13}{Equation\nobreakspace 8.13\null } writes $\operatorname{Conj}_{r+1}$ as $\Hom_{\operatorname{Conj}_r}$ followed by pre- and postcomposition with $a_{r,-}^*$ and $a_{r,+}$.
  Here $\Hom_{\operatorname{Conj}_r}$ is natural on $\mathcal{U}_{r+1}$ by the induction hypothesis restricted along $K_{r-1}(f)\to K_r(f)$.
  The composition $\mu$ is natural in the target (\lk{lemma.8.7.18}{Lemma\nobreakspace 8.7.18\null }).
  The cells $a_{r,\pm}$ are natural in $f$ by \lk{section*.1043}{Proposition\nobreakspace 8.7.31\null \nobreakspace\textup{{\textup  {(i)}}\null }}, and $a_{r,-}^*=\Gamma_{r+1}(a_{r,-})\circ\overline{j}_{-,c_{r+1}}$ is natural in $f$ because $\Gamma_{r+1}$ is a functor (\lk{notation.8.7.27}{Notation\nobreakspace 8.7.27\null }).
  All of them are pushed forward along the given map $K_r(f)\to A$.
  \item The assignment $(f,x)\mapsto(f,K_{i-1}(f)\to A_Z\to A_Z^\pm\to B^Z)$ is a functor $\cP_Z(F)\to\mathcal{U}_i$ by~(a) and~(c).
  Transposing $c_k\xrightarrow{p}B\to B^Z$ with lower boundary $S_{<i}$ gives a natural arrow $\widetilde p\colon\const_{c_1}\to H_i(B^Z;S)$, and $\operatorname{Conj}_i$ of~(d) carries it to the natural arrow $\operatorname{Conj}_i(\widetilde p)\colon\const_{c_1}\to H_i(B^Z;T)$, the middle factor of \lk{equation.8.19}{Equation\nobreakspace 8.19\null }.
  The reversal $a_{i,-}^\vee$ is the image of $a_{i,-}$ under the functor $(-)^{\opd{k}}$ followed by the natural map $A_Z^{\opd{k}}\to A_Z^\pm\to B^Z$, so it is natural on $\cP_Z(F)$.
  Composing in $H_i(B^Z;T)$ with the natural composition of \lk{lemma.8.7.18}{Lemma\nobreakspace 8.7.18\null }, the mark $p^Z$ of \lk{equation.8.19}{Equation\nobreakspace 8.19\null } is a natural transformation $\const_{c_k}\Rightarrow B^Z$ on $\cP_Z(F)$, and its marked-boundary identification is natural as well.
\end{enumerate}
A functor into the comma category $(V_k^{\mathrm{real}}\downarrow\const_k^{\mathrm{mk}})$ is a triple consisting of a functor to $\cB_k(F)$, a functor to $\cA_{F,k}^{\mathrm{real},\mathrm{mk}}$, and a natural transformation between their images in $\cD_k^{\mathrm{real}}(F)$.
The triple $(t_Z\circ\pr_1,\,(B^Z,p^Z,W^Z,\lambda^Z),\,\gamma^Z)$ is such a triple, and it lands in the full subcategory $\widehat{\cE}_k(F)$ by the objectwise check.
This defines $\cT_Z$; the equality $\widehat\partial_k\circ\cT_Z=t_Z\circ\pr_1$ holds because $\widehat\partial_k$ is the first projection.
Restricting to the fibre over $f$ gives $\cT_{Z(f)}$.

\emph{The collapse transformation and its mark identity.}
Let $Z\in\{\sC,\sV,\sT\}$.
By \lk{section*.1014}{Lemma\nobreakspace 8.7.17\null \nobreakspace\textup{{\textup  {(iii)}}\null }} and~\lk{section*.1051}{\textup{{\textup  {(i)}}\null }}, the collapse $(A_Z^\pm,P_Z^\pm)\to(B_i^{\mathrm{col}},M_i^{\mathrm{col}})$ is natural on $\operatorname{Ar}(\cB_k(F))$.
Its target is $\sigma(s_Z(f))$: the collapse target at an endpoint is $D_\bullet$ for $\sC$ and $E_\bullet$ otherwise (\lk{equation.8.7}{Equation\nobreakspace 8.7\null }), and $s_{\sC}(f)=b$ while $s_{\sV}(f)=s_{\sT}(f)=b'$; here $I_k^{\leq i}=I_k$.
By \lk{section*.979}{Proposition\nobreakspace 8.6.21\null \nobreakspace\textup{{\textup  {(ii)}}\null }}, it restricts to the identity on the initial endpoint and to $\sigma(w_Z(f))$ on the terminal endpoint.
On $\cP_Z(F)$, compose it with the natural cocone map $\sigma(s_Z(f))\to(B,W)$ of~(b).
The result agrees with $\id_{(B,W)}$ on $\sigma(s_Z(f))$, so the pushout functor of~(c) yields a natural morphism $c_{(f,x)}\colon(B^Z,W^Z)\to(B,W)$ over $F$.
Pull the natural collapse comparisons of \lk{section*.1044}{Proposition\nobreakspace 8.7.31\null \nobreakspace\textup{{\textup  {(ii)}}\null }} back along $\pr_1$ and compose them with $\sigma(s_Z(f))\to(B,W)$.
Then $c_{(f,x)}$ carries $a_{i,\pm}$ to identities and each lower conjugation in $B$ to whiskering by units, naturally on $\cP_Z(F)$.
The doubled collapse is $(-)^{\opd{k}}$ of the original on the reversed summand, and $(1_y)^{\opd{k}}=1_y$, so it also sends $a_{i,-}^\vee$ to an identity.
The Segal unit equivalences are natural in the target (\lk{section*.1017}{Lemma\nobreakspace 8.7.18\null \nobreakspace\textup{{\textup  {(i)}}\null }}).
Hence $c_{(f,x)}$ sends $p^Z$ to $1\cdot p\cdot1\simeq p$, naturally on $\cP_Z(F)$; this is the mark identity.
The terminal cocone $\gamma^Z$ followed by $c_{(f,x)}$ equals $V_k^{\mathrm{real}}(w_Z(f))$ followed by the cocone $\gamma$ of $x$.
So the triple $(w_Z\circ\pr_1,\,c,\,\textnormal{this identification})$ is a morphism $\cT_Z\Rightarrow\pr_2$ in $\Fun(\cP_Z(F),(V_k^{\mathrm{real}}\downarrow\const_k^{\mathrm{mk}}))$, by the same description of functors into a comma category.
This is $\tau_Z$, and $\widehat\partial_k\tau_Z=w_Z\circ\pr_1$ by construction.

\emph{Assertion~\lk{section*.1053}{\textup{{\textup  {(iii)}}\null }}.}
For $Z_{21}\in\{\sH,\sQ\}$ with halves $Z_1,Z_2$, the half maps $(A_{Z_1}^\pm,P_{Z_1}^\pm)\to(A_{Z_{21}}^\pm,P_{Z_{21}}^\pm)$ and $(A_{Z_2}^\pm,P_{Z_2}^\pm)\to(A_{Z_{21}}^\pm,P_{Z_{21}}^\pm)$ agree on $(M_\partial,W_{M,\partial})$ by \lk{section*.980}{Proposition\nobreakspace 8.6.21\null \nobreakspace\textup{{\textup  {(iii)}}\null }} and \lk{section*.1015}{Lemma\nobreakspace 8.7.17\null \nobreakspace\textup{{\textup  {(iv)}}\null }}.
Pushout pasting therefore yields a natural map
\[
  (B^{Z_1})^{Z_2}
  \simeq B\mathop{\amalg}_{S_\partial}\bigl(A_{Z_1}^\pm\mathop{\amalg}_{M_\partial}A_{Z_2}^\pm\bigr)
  \longrightarrow B\mathop{\amalg}_{S_\partial}A_{Z_{21}}^\pm
  =B^{Z_{21}}
\]
and the matching presentation map $(W^{Z_1})^{Z_2}\to W^{Z_{21}}$ over $F$, preserving the outer boundary cocone from $V_k^{\mathrm{real}}(T)$.
Inside $A_{Z_{21}}^\pm$, \lk{proposition.8.7.32}{Proposition\nobreakspace 8.7.32\null } supplies $\delta_i\colon\operatorname{Conj}_i^{21}\simeq\operatorname{Conj}_i^2\operatorname{Conj}_i^1$ and $a_{i,\epsilon}^{21}\simeq a_{i,\epsilon}^2\cdot\operatorname{Conj}_i^2(a_{i,\epsilon}^1)$.

We verify by induction on $1\leq s\leq i$ that $k$-reversal $(-)^{\opd{k}}$ commutes with $\operatorname{Conj}_s^2$ on $k$-cells $u\colon c_k\to A_{Z_{21}}$ with lower boundary $M_{<s}$.
For $s=1$, $\operatorname{Conj}_1^2=\id$ and the claim holds.
For $1\leq s\leq i-1$, $\operatorname{Conj}_{s+1}^2(u)=a_{s,+}^2\circ_s\operatorname{Conj}_s^2(u)\circ_s(a_{s,-}^2)^*$ is the image of the walking whiskering on $\theta_{s,k}=c_{s+1}\amalg_{c_s}c_k\amalg_{c_s}c_{s+1}$, whose whiskers $a_{s,+}^2,(a_{s,-}^2)^*$ have dimension $s+1\leq i<k$ and lie in $A_{Z_{21},\leq i}$.
Because $s+1<k$, $(-)^{\opd{k}}$ fixes $c_{s+1}$ and preserves $\circ_s$-order (\lk{proposition.4.2.2}{Proposition\nobreakspace 4.2.2\null }), so $(\operatorname{Conj}_{s+1}^2(u))^\vee\simeq a_{s,+}^2\circ_s(\operatorname{Conj}_s^2(u))^\vee\circ_s(a_{s,-}^2)^*$.
This completes the induction.
Since $(-)^{\opd{k}}$ reverses $\circ_i$-composition (\lk{proposition.4.2.2}{Proposition\nobreakspace 4.2.2\null }), applying $(-)^{\opd{k}}$ to $a_{i,-}^{21}\simeq a_{i,-}^2\cdot\operatorname{Conj}_i^2(a_{i,-}^1)$ yields the equivalence
\[
  \bigl(a_{i,-}^{21}\bigr)^\vee
  \;\simeq\;
  \operatorname{Conj}_i^2\bigl((a_{i,-}^1)^\vee\bigr)\cdot(a_{i,-}^2)^\vee
  \qquad\textnormal{in }H_i(A_{Z_{21}}^\pm;T).
\]
Push the comparisons of the outer arrows forward along $A_{Z_{21}}^\pm\to B^{Z_{21}}$.
Take $\delta_i$ at the target $K_{i-1}\to A_{Z_{21}}^\pm\to B^{Z_{21}}$, and apply it to the arrow represented by $p$.
Its construction is natural under $K_{i-1}$, so its two endpoint paths are the images of those used in the outer comparisons.
Expanding the composite mark of $\cT_{Z_2}(\cT_{Z_1}(x))$ by preservation of composition by $\operatorname{Conj}_i^2$ gives the equivalences
\begin{equations*}[rL]
  (p^{Z_1})^{Z_2}
  &=a_{i,+}^2\cdot\operatorname{Conj}_i^2\bigl(a_{i,+}^1\cdot\operatorname{Conj}_i^1(p)\cdot(a_{i,-}^1)^\vee\bigr)\cdot(a_{i,-}^2)^\vee\\
  &\simeq\bigl(a_{i,+}^2\cdot\operatorname{Conj}_i^2(a_{i,+}^1)\bigr)\cdot\operatorname{Conj}_i^2\operatorname{Conj}_i^1(p)\cdot\bigl(\operatorname{Conj}_i^2((a_{i,-}^1)^\vee)\cdot(a_{i,-}^2)^\vee\bigr)\\
  &\simeq a_{i,+}^{21}\cdot\operatorname{Conj}_i^{21}(p)\cdot(a_{i,-}^{21})^\vee\\
  &=p^{Z_{21}},
\end{equations*}
naturally in $x\in\widehat{\cE}_k(F)_S$ and fixing the boundary profile $T$.
This yields $\cT_{Z_2}\circ\cT_{Z_1}\Rightarrow\cT_{Z_{21}}$.
For either middle face $\varphi\colon Z\to Z'$, that is, $\sC\to\sH$ or $\sT\to\sQ$, use the labelled tower map of \lk{section*.980}{Proposition\nobreakspace 8.6.21\null \nobreakspace\textup{{\textup  {(iii)}}\null }} and \lk{section*.1015}{Lemma\nobreakspace 8.7.17\null \nobreakspace\textup{{\textup  {(iv)}}\null }}.
By \lk{section*.1028}{Lemma\nobreakspace 8.7.24\null \nobreakspace\textup{{\textup  {(i)}}\null }}, it identifies $\varphi_*F^{Z,(0)}$ with $F^{Z',(0)}$ relative to the outer endpoints.
At level $r-1$, restriction to $(r,\pm)$ identifies the cells $a_{r,\pm}$, so $\Gamma_{r+1}$ identifies their reversals and cancellation cells.
For $r<i$, \lk{equation.8.13}{Equation\nobreakspace 8.13\null } and \lk{section*.1031}{Lemma\nobreakspace 8.7.26\null \nobreakspace\textup{{\textup  {(i)}}\null }} then identify the next conjugation functor and $F^{(r)}$ under $\varphi$.
Doubling the tower map and gluing it with $\id_{(B,W)}$ over the initial endpoint gives a map that preserves the terminal cocone and, by naturality of top reversal and composition, all three factors of \lk{equation.8.19}{Equation\nobreakspace 8.19\null }.
It is natural in $x$ over the identity of the terminal profile.
\end{proof}

\needspace{10\baselineskip}
We now prove realization flatness of globe probes in every dimension.

\begin{lemma}[Globe probes in degree zero]
\label{lem:actnec-degree-zero-probes}
Let $n\geq0$ and $F\in\PSh(\Mol_n^+)$, with \lk{convention.8.7.2}{Convention\nobreakspace 8.7.2\null }, and put $T=J_0^nc_0$.
\begin{enumerate}[label=\textup{(\roman*)}]
  \item\ilb{item:actnec-degree-zero-probes-arrows}
  Every arrow into $T$ is active, and every active arrow out of $T$ is an equivalence.
  \item\ilb{item:actnec-degree-zero-probes-presentations}
  Every generalized presentation $\nu\colon W\to\yo T$ is an equivalence.
  \item\ilb{item:actnec-degree-zero-probes-spaces}
  There is an equivalence $\cE_0(F)=\cK_0(F)\simeq F(T)$, natural in $F$, and for $n\geq1$ an equivalence $\cB_1(F)\simeq F(T)^2$, natural in $F$.
\end{enumerate}
\end{lemma}
\begin{proof}[prf:actnec-degree-zero-probes]
Put $\cC=\Mol_n^+$.
By \lk{definition.3.3.1}{Definition\nobreakspace 3.3.1\null }, \lk{convention.7.2.37}{Convention\nobreakspace 7.2.37\null }, \lk{definition.8.2.38}{Definition\nobreakspace 8.2.38\null } and \lk{section*.878}{Proposition\nobreakspace 8.2.36\null \nobreakspace\textup{{\textup  {(ii)}}\null }}, $T$ is the identity extension of the $0$-atom and $\rho_nT\simeq c_0$.

\emph{Assertion~\lk{section*.1055}{\textup{{\textup  {(i)}}\null }}.}
For $n=0$ both assertions follow from \lk{convention.7.1.47}{Convention\nobreakspace 7.1.47\null }.
Let $n\geq1$, and write $m_P\colon c_n\actto\rho_nP$ for the mark of $P\in\cC$ (\lk{definition.3.1.1}{Definition\nobreakspace 3.1.1\null }, \lk{theorem.7.1.41}{Theorem\nobreakspace 7.1.41\null }, \lk{construction.7.1.44}{Construction\nobreakspace 7.1.44\null }).
For $u\colon P\to T$ we have $(\rho_nu)m_P\simeq m_T$, since $\Map(c_n,c_0)\simeq\ast$ (\lk{section*.61}{Proposition\nobreakspace 1.1.28\null \nobreakspace\textup{{\textup  {(ii)}}\null }}).
Both marks are active, so $\rho_nu$ is active (\lk{section*.86}{Proposition\nobreakspace 1.2.15\null \nobreakspace\textup{{\textup  {(iv)}}\null }}), and so is $u$ (\lk{lemma.8.1.9}{Lemma\nobreakspace 8.1.9\null }).
In the other direction, $\cC^{\Act}\simeq\Mol_n$ (\lk{theorem.7.1.41}{Theorem\nobreakspace 7.1.41\null }).
On active arrows, $J_0^n$ is the composite of the fully faithful identity extensions with cosieve image of \lk{section*.278}{Theorem\nobreakspace 3.2.3\null \nobreakspace\textup{{\textup  {(iv)}}\null }} (\lk{section*.878}{Proposition\nobreakspace 8.2.36\null \nobreakspace\textup{{\textup  {(ii)}}\null }}).
An active arrow out of $T$ therefore has its target in the image of the last extension and lifts through it by full faithfulness.
Repeating this argument down to $\Mol_0\simeq\ast$ (\lk{lemma.3.1.18}{Lemma\nobreakspace 3.1.18\null }) exhibits the arrow as the image of an equivalence.

\emph{Assertion~\lk{section*.1056}{\textup{{\textup  {(ii)}}\null }}.}
For every $u\colon P\to T$, the active-cartesian square for $u$ gives an equivalence
\[
  u^*\colon\fib_{\id_T}(\nu_T)\xrightarrow{\ \simeq\ }\fib_u(\nu_P).
\]
The left side is contractible because $\id_T$ is an inert occurrence of the atom $T$ (\lk{definition.8.3.16}{Definition\nobreakspace 8.3.16\null }).
Thus every $\nu_P$ is an equivalence, including when $\Map_{\cC}(P,T)$ is empty, in which case $W(P)$ is empty too.

\emph{Assertion~\lk{section*.1057}{\textup{{\textup  {(iii)}}\null }}.}
The functor $\ast\to\cC_{T/}^{\Act}$ selecting $\id_T$ is an equivalence: the space of triangles from $\id_T$ to an active $a\colon T\actto B$ is the fibre over $a$ of precomposition with $\id_T$, hence contractible, and each such triangle is an equivalence since $a$ is.
Pulling back along the target projection of $\cG_n^0$ gives an equivalence
\[
  \cG_n^0\mathop{\times}_{\cC}\{T\}\xrightarrow{\ \simeq\ }\cJ_{\cG}^{\Act}(T)
\]
(\lk{definition.8.3.17}{Definition\nobreakspace 8.3.17\null }, \lk{convention.8.7.2}{Convention\nobreakspace 8.7.2\null }).
The left side is a full subcategory of $\PSh(\cC)_{/\yo T}$ (\lk{construction.8.3.1}{Construction\nobreakspace 8.3.1\null }).
It contains the terminal object $\id_{\yo T}$ (\lk{definition.8.3.4}{Definition\nobreakspace 8.3.4\null }, \lk{section*.986}{Lemma\nobreakspace 8.7.1\null \nobreakspace\textup{{\textup  {(i)}}\null }}), and every object is equivalent to it by its augmentation, by~\lk{section*.1056}{\textup{{\textup  {(ii)}}\null }}.
Thus the probe with identity mark and identity augmentation exhibits $\ast\simeq\cJ_{\cG}^{\Act}(T)$.
Pulling the right fibration of \lk{section*.996}{Definition\nobreakspace 8.7.5\null \nobreakspace\textup{{\textup  {(2)}}\null }} back along this equivalence identifies its total category with its fibre there.
Hence \lk{section*.999}{Definition\nobreakspace 8.7.9\null \nobreakspace\textup{{\textup  {(1)}}\null }} and the Yoneda lemma give
\[
  \cE_0(F)=\cK_0(F)\simeq\Map_{\PSh(\cC)}(\yo T,F)\simeq F(T),
\]
naturally in $F$, since maps of labels act by postcomposition.
For $n\geq1$, \lk{section*.1000}{Definition\nobreakspace 8.7.9\null \nobreakspace\textup{{\textup  {(2)}}\null }} gives $\cB_1(F)=\cE_0(F)\times_{\cB_0(F)}\cE_0(F)\simeq F(T)^2$, because $\cB_0(F)\simeq\ast$.
\end{proof}
\begin{theorem}[Realization flatness of ambient and ordinary globe probes]
\label{thm:amb-globe-flatness}
Let $n\geq0$ and $F\in\PSh(\Mol_n^+)$, with \lk{convention.8.7.2}{Convention\nobreakspace 8.7.2\null }.
\begin{enumerate}[label=\textup{(\roman*)}]
  \item\ilb{item:amb-globe-flatness-ambient}
  For every $1\leq k\leq n$, the boundary functor $\widehat\partial_k\colon\widehat{\cE}_k(F)\to\cB_k(F)$ of \lk{definition.8.7.13}{Definition\nobreakspace 8.7.13\null } is a realization fibration (\lk{definition.8.4.2}{Definition\nobreakspace 8.4.2\null }).
  \item\ilb{item:amb-globe-flatness-ordinary}
  For every $0\leq k\leq n$, the boundary functor $\partial_k\colon\cE_k(F)\to\cB_k(F)$ of \lk{definition.8.7.9}{Definition\nobreakspace 8.7.9\null } is a realization fibration, and the forgetful functor $p_k\colon\cE_k(F)\to\cK_k(F)$ (\lk{lemma.8.7.11}{Lemma\nobreakspace 8.7.11\null }) induces an equivalence $\abs{\cE_k(F)}\xrightarrow{\simeq}(\NecOp F)(J_k^n c_k)$, natural in $F$.
\end{enumerate}
\end{theorem}
\begin{proof}[prf:amb-globe-flatness]
\emph{Assertion~\lk{section*.1059}{\textup{{\textup  {(i)}}\null }}.}
Let $1\leq k\leq n$, and write $\widehat{\cE}=\widehat{\cE}_k(F)$ and $\cB=\cB_k(F)$.
Both $\widehat{\cE}$ and $\cB$ are essentially small: $\cG_k^0$, $\cF_k^0$, and $\cG_{\mathrm{real}}^0$ are essentially small (\lk{lemma.8.7.1}{Lemma\nobreakspace 8.7.1\null }) and $\PSh(\Mol_n^+)$ and $\Free_n$ are locally small, so $\cB$ and $\cA_{F,k}^{\mathrm{real},\mathrm{mk}}$ are essentially small and $\cD_k^{\mathrm{real}}(F)$ is locally small; hence the comma category $(V_k^{\mathrm{real}}\downarrow\const_k^{\mathrm{mk}})$ and its full subcategory $\widehat{\cE}$ (\lk{definition.8.7.13}{Definition\nobreakspace 8.7.13\null }) are essentially small.
For $k=1$, $\cB_1(F)\simeq F(J_0^nc_0)^2$ is a space (\lk{section*.1057}{Lemma\nobreakspace 8.7.35\null \nobreakspace\textup{{\textup  {(iii)}}\null }}), so $\widehat\partial_1$ is a realization fibration by \lk{section*.921}{Lemma\nobreakspace 8.4.5\null \nobreakspace\textup{{\textup  {(i)}}\null }}.
Assume $k\geq2$.
We verify the two hypotheses of \lk{proposition.8.4.4}{Proposition\nobreakspace 8.4.4\null }.

\emph{Step~1: backward rectification on $\cM_b=b/\widehat\partial_k$.}
Fix $b\in\cB$, put $\cM_b=b/\widehat\partial_k$, and write $j_b\colon\widehat{\cE}_b\to\cM_b$, $e\mapsto(e,\id_b)$, for the strict-fibre inclusion.
An object of $\cM_b$ is a pair $(e,v)$ with $e\in\widehat{\cE}$ and $v\colon b\to\widehat\partial_k(e)$ in $\cB$.
For the backward shape $\sV=(1,\{0\})$ we have $(s_{\sV},t_{\sV})=(\ev_1,\ev_0)$ (\lk{section*.1009}{Definition\nobreakspace 8.7.15\null \nobreakspace\textup{{\textup  {(c)}}\null }}), so
\[
  \cM_b
  \;\simeq\;
  \{b\}\mathop{\times}_{\cB}\operatorname{Ar}(\cB)\mathop{\times}_{\ev_1,\,\cB,\,\widehat\partial_k}\widehat{\cE}
  \;=\;
  \{b\}\mathop{\times}_{\cB,\,t_{\sV}\pr_1}\cP_{\sV}(F),
  \qquad
  (e,v)\longleftrightarrow(v,e).
\]
Thus $(e,v)\mapsto(v,\sV)$ is an $\cM_b$-indexed coherent family of strip systems, and its boundary arrows are active by \lk{section*.1008}{Definition\nobreakspace 8.7.15\null \nobreakspace\textup{{\textup  {(b)}}\null }}.
Restrict the transport functor $\cT_{\sV}\colon\cP_{\sV}(F)\to\widehat{\cE}$ of \lk{section*.1052}{Proposition\nobreakspace 8.7.34\null \nobreakspace\textup{{\textup  {(ii)}}\null }} to $\cM_b$.
Since $\widehat\partial_k\circ\cT_{\sV}=t_{\sV}\circ\pr_1=\ev_0\circ\pr_1$ is constant at $b$ on $\cM_b$, the restriction factors through the fibre $\widehat{\cE}_b=\{b\}\times_{\cB}\widehat{\cE}$ and defines a functor
\[
  R_b\colon\cM_b\longrightarrow\widehat{\cE}_b,
  \qquad
  (e,v)\longmapsto\cT_{\sV(v)}(e).
\]
Restrict the collapse transformation $\tau_{\sV}\colon\cT_{\sV}\Rightarrow\pr_2$ of \lk{section*.1052}{Proposition\nobreakspace 8.7.34\null \nobreakspace\textup{{\textup  {(ii)}}\null }} to $\cM_b$.
Its image under $\widehat\partial_k$ is $w_{\sV}\circ\pr_1$, whose component at $(e,v)$ is $v\colon b\to\widehat\partial_k(e)$ (\lk{section*.1010}{Definition\nobreakspace 8.7.15\null \nobreakspace\textup{{\textup  {(d)}}\null }}).
A natural transformation of functors $\cK\to\cM_b$ from $(G_1,u_1)$ to $(G_2,u_2)$ is a natural transformation $\alpha\colon G_1\Rightarrow G_2$ in $\Fun(\cK,\widehat{\cE})$ together with an identification $\widehat\partial_k(\alpha)\circ u_1\simeq u_2$, because $\Fun(\cK,b/\widehat\partial_k)\simeq\Fun(\cK,\widehat{\cE})\times_{\Fun(\cK,\cB)}\Fun(\cK,\cB)_{\const_b/}$.
Apply this to $(G_1,u_1)=(R_b,\id_b)$, $(G_2,u_2)=(\pr_{\widehat{\cE}},v)$, and $\alpha=\tau_{\sV}|_{\cM_b}$.
This yields a natural transformation
\[
  \tau\colon j_b\circ R_b\Longrightarrow\id_{\cM_b},
\]
whose component at $(e,v)$ sends the transported mark to the mark of $e$ (the mark identity of \lk{section*.1052}{Proposition\nobreakspace 8.7.34\null \nobreakspace\textup{{\textup  {(ii)}}\null }}).
For every $e_1,e_2\in\widehat{\cE}_b$, the mapping space $\Map_{\cM_b}(j_b(e_1),j_b(e_2))$ identifies with the fibre over $\id_b$ of $\widehat\partial_k\colon\Map_{\widehat{\cE}}(e_1,e_2)\to\Map_{\cB}(b,b)$, hence with $\Map_{\widehat{\cE}_b}(e_1,e_2)$.
Thus $j_b$ is fully faithful, so $\tau j_b\colon j_b R_b j_b\Rightarrow j_b$ lifts uniquely to a natural transformation $\eta\colon R_b j_b\Rightarrow\id_{\widehat{\cE}_b}$ satisfying $j_b\eta\simeq\tau j_b$.

\emph{Step~2: initiality of $j_b\colon\widehat{\cE}_b\to\cM_b$.}
Fix $z\in\cM_b$ and put $\cL_z=\widehat{\cE}_b\times_{\cM_b}(\cM_b)_{/z}$.
Define the endofunctor $\Phi_z\colon\cL_z\to\cL_z$ by $\Phi_z(e,\psi)=(R_b j_b(e),\,\psi\circ j_b(\eta_e))$.
The morphisms $\eta_e\colon R_b j_b(e)\to e$ define a natural transformation $\Phi_z\Rightarrow\id_{\cL_z}$.
By naturality of $\tau$, the morphisms $R_b(\psi)\colon R_b j_b(e)\to R_b(z)$ satisfy $\tau_z\circ j_b(R_b(\psi))\simeq\psi\circ\tau_{j_b(e)}\simeq\psi\circ j_b(\eta_e)$.
They therefore define a natural transformation $\Phi_z\Rightarrow\const_{(R_b(z),\tau_z)}$.
Taking groupoid completions contracts $\abs{\cL_z}\simeq\ast$.
By \lk{section*.3053}{Proposition\nobreakspace A.1.3\null \nobreakspace\textup{{\textup  {(ii)}}\null }}, $j_b$ is initial; in particular, $\abs{j_b}\colon\abs{\widehat{\cE}_b}\xrightarrow{\simeq}\abs{b/\widehat\partial_k}$ is an equivalence \cite[{Proposition~7.2.1.5(1), \href{https://kerodon.net/tag/02N5}{Tag\nobreakspace 02N5}}]{Lur18}.

\emph{Step~3: forward and backward transitions are inverse after realization.}
Fix a morphism $f\colon b\to b'$ in $\cB$, and set $T_f^+=\cT_{\sU(f)}\colon\widehat{\cE}_b\to\widehat{\cE}_{b'}$ and $T_f^-=\cT_{\sV(f)}\colon\widehat{\cE}_{b'}\to\widehat{\cE}_b$.
By \lk{section*.1053}{Proposition\nobreakspace 8.7.34\null \nobreakspace\textup{{\textup  {(iii)}}\null }} and the initial-endpoint collapses $\tau_{\sC}$ and $\tau_{\sT}$ of \lk{section*.1052}{Proposition\nobreakspace 8.7.34\null \nobreakspace\textup{{\textup  {(ii)}}\null }} restricted to the fibres over $f$ (where they lie over $w_{\sC}(f)=\id_b$ and $w_{\sT}(f)=\id_{b'}$, hence are natural transformations of functors into $\widehat{\cE}_b$ and $\widehat{\cE}_{b'}$), we obtain natural zigzags of endofunctors
\[
  T_f^-\circ T_f^+\Longrightarrow\cT_{\sH(f)}\Longleftarrow\cT_{\sC(f)}\Longrightarrow\id_{\widehat{\cE}_b},
  \qquad
  T_f^+\circ T_f^-\Longrightarrow\cT_{\sQ(f)}\Longleftarrow\cT_{\sT(f)}\Longrightarrow\id_{\widehat{\cE}_{b'}}.
\]
Groupoid completion sends every natural transformation to a homotopy, so $\abs{T_f^-}$ and $\abs{T_f^+}$ are inverse equivalences.

\emph{Step~4: invertibility of comma transitions.}
For $f\colon b\to b'$, evaluating $\tau$ along $f^*\circ j_{b'}\colon\widehat{\cE}_{b'}\to b/\widehat\partial_k$, $e'\mapsto(e',f)$, gives $R_b(f^*(j_{b'}(e')))=T_f^-(e')$ and therefore a natural transformation
\[
  \tau_{f^* j_{b'}}\colon j_b\circ T_f^-\Longrightarrow f^*\circ j_{b'}
  \qquad\textnormal{in }\Fun(\widehat{\cE}_{b'},\,b/\widehat\partial_k).
\]
Passing to groupoid completions produces a homotopy-commutative square in $\Spa$,
\[
  \dg{128}{109.64783pt}{32.43178pt}{31.56487pt}
\]
By two-out-of-three, $\abs{f^*}$ is an equivalence.
Applying \lk{proposition.8.4.4}{Proposition\nobreakspace 8.4.4\null }\lk{section*.918}{\textup{{\textup  {(i)}}\null }}--\lk{section*.919}{\textup{{\textup  {(ii)}}\null }} proves that $\widehat\partial_k$ is a realization fibration.

\emph{Assertion~\lk{section*.1060}{\textup{{\textup  {(ii)}}\null }}.}
For $k=0$, $\cB_0(F)=\ast$ is a space, so $\partial_0$ is a realization fibration (\lk{section*.921}{Lemma\nobreakspace 8.4.5\null \nobreakspace\textup{{\textup  {(i)}}\null }}).
For $1\leq k\leq n$, $\partial_k$ is a realization fibration by~\lk{section*.1059}{\textup{{\textup  {(i)}}\null }} and \lk{proposition.8.7.14}{Proposition\nobreakspace 8.7.14\null }.
Finally, let $0\leq k\leq n$.
The unit and counit of $p_k\dashv s_k$ (\lk{lemma.8.7.11}{Lemma\nobreakspace 8.7.11\null }) give homotopies exhibiting $\abs{p_k}\colon\abs{\cE_k(F)}\xrightarrow{\simeq}\abs{\cK_k(F)}$ and $\abs{s_k}$ as inverse equivalences, naturally in $F$.
By \lk{section*.996}{Definition\nobreakspace 8.7.5\null \nobreakspace\textup{{\textup  {(2)}}\null }} and \lk{section*.3057}{Proposition\nobreakspace A.1.9\null \nobreakspace\textup{{\textup  {(ii)}}\null }}, $\abs{\cK_k(F)}$ is the colimit of $\Map(W,F)$ over $\cJ_{\cG}^{\Act}(J_k^nc_k)^{\op}$.
The family $\cG_n^0$ contains $\cN_n$ (\lk{section*.986}{Lemma\nobreakspace 8.7.1\null \nobreakspace\textup{{\textup  {(i)}}\null }}), so \lk{corollary.8.3.26}{Corollary\nobreakspace 8.3.26\null } identifies this colimit with $(\NecOp F)(J_k^n c_k)$, naturally in $F$.
\end{proof}

\begin{lemma}[Atomic slices of a $1$-discrete molecule decompose as pushouts of cones]
\label{lem:actnec-atom-slice-pushout}
Let $n\geq0$, let $X\in\Mol_n$ be a $1$-discrete $n$-molecule (\lk{definition.2.6.5}{Definition\nobreakspace 2.6.5\null }), and for $0\leq k\leq n$ write $X_{\leq k}=\Free(\Gen(X)_{\leq k})$ and $\mathcal I_k(X)=(\Atom_n)_{/\Gen(X_{\leq k})}$.
For $1\leq k\leq n$ and $e\in\Gen_k(X)$, write $A_e\inertto X_{\leq k}$ for the supporting $k$-atom of $e$ (\lk{proposition.3.3.4}{Proposition\nobreakspace 3.3.4\null }) and $S_e=(\Atom_n)_{/\Gen(\partial A_e)}$.
Then the canonical functor
\[
  \mathcal I_{k-1}(X)\mathop{\amalg}_{\coprod_{e\in\Gen_k(X)}S_e}\coprod_{e\in\Gen_k(X)}S_e^{\triangleright}
  \xrightarrow{\ \simeq\ }\mathcal I_k(X)
\]
is an equivalence in $\CatInf$.
\end{lemma}
\begin{proof}[prf:actnec-atom-slice-pushout]
Fix $1\leq k\leq n$, put $D=\mathcal I_{k-1}(X)$, $I=\mathcal I_k(X)$ and $E=\Gen_k(X)$, and write $u_e\colon S_e\to D$ for postcomposition with $\Gen(\partial A_e)\to\Gen(X_{\leq k-1})$ and $t_e=(A_e\inertto X_{\leq k})\in I$.
For every $k$-atom $B\in\Atom_n$, every computad map $\eta\colon\Gen(B)\to\Gen(A_e)$ sends the unique $k$-generator of $B$ to that of $A_e$, hence induces an inert map $\partial B\inertto\partial A_e$ under $\partial c_k$.
Left cancellation of active maps (\lk{section*.86}{Proposition\nobreakspace 1.2.15\null \nobreakspace\textup{{\textup  {(iv)}}\null }}) makes $\partial B\to\partial A_e$ active as well as inert, hence an equivalence (\lk{proposition.1.2.15}{Proposition\nobreakspace 1.2.15\null }), so $\eta$ is an equivalence.
Because $\Gen(A_e)_{\leq k-1}=\Gen(\partial A_e)$ (\lk{definition.3.3.1}{Definition\nobreakspace 3.3.1\null }, \lk{corollary.2.3.24}{Corollary\nobreakspace 2.3.24\null }) and $\id_{A_e}$ is terminal in $(\Atom_n)_{/\Gen(A_e)}$, we obtain $(\Atom_n)_{/\Gen(A_e)}\simeq S_e^{\triangleright}$ with cone point $\id_{A_e}$, mapping spaces into the cone point contractible, and no arrows from the cone point to the base.
The space of composites with $\Gen(A_e)\to\Gen(X_{\leq k})$ is contractible, so the same holds for $I_{/t_e}\simeq(\Atom_n)_{/\Gen(A_e)}$, with $D\times_II_{/t_e}\simeq S_e$.

Restriction of presheaves on atoms to lower dimensions computes truncation (\lk{theorem.3.3.12}{Theorem\nobreakspace 3.3.12\null }), so $I$ contains only atoms of dimension at most $k$, and $D$ is its full sieve on those of dimension less than $k$.
Every $k$-atom mapping computadically into $\Gen(X_{\leq k})$ picks a unique generator $e\in E$ and factors uniquely through $A_e\inertto X_{\leq k}$ (\lk{proposition.3.3.4}{Proposition\nobreakspace 3.3.4\null }).
Hence the complement of $D$ in $I$ is the discrete full subcategory on the objects $t_e$.

Denote the pushout by $\mathcal P$, its comparison functor by $p\colon\mathcal P\to I$, its structure functor by $j\colon D\to\mathcal P$, and the image of the $e$th cone point by $v_e$, so that $pj$ is the inclusion and $p(v_e)=t_e$.
The defining cocone factors through the full subcategory on the objects $j(x)$ and $v_e$, so by the universal property of the pushout these objects exhaust $\mathcal P$ up to equivalence.
For each such object $z$, put $F_z=\Map_I(pz,p(-))$.
We show that for every $H\colon\mathcal P\to\Spa$ evaluation at $\id_{pz}$ is an equivalence
\[
  \Map_{\Fun(\mathcal P,\Spa)}(F_z,H)\xrightarrow{\ \simeq\ }H(z).
\]
Restriction identifies $\Fun(\mathcal P,\Spa)$ with the pullback
\[
  \Fun(D,\Spa)\mathop{\times}_{\prod_{e\in E}\Fun(S_e,\Spa)}\prod_{e\in E}\Fun(S_e^{\triangleright},\Spa),
\]
and its mapping spaces are the corresponding pullbacks.

For $z=v_e$, the functor $F_z$ is empty on $D$ and on the other cones, because $D$ is a sieve in $I$ and the objects $t_f$ span a discrete subcategory.
On the $e$th cone it is empty on the base and contractible at the cone point, so it is corepresented by the cone point.
Thus every factor of the mapping-space pullback is contractible except the one for this cone, which is $H(v_e)$ by the Yoneda lemma.

For $z=j(x)$ with $x=(A,\xi)$ and $\dim A<k$, the restriction of $F_z$ to $D$ is $\Map_D(x,-)$.
On each cone, $F_z$ is a colimit cocone: composition induces the equivalences
\begin{equations*}[rL]
  \colim_{(B,\eta)\in S_e}\Map_D\bigl(x,u_e(B,\eta)\bigr)
  &\simeq\colim_{(B,\eta)\in S_e}\fib_\xi\bigl(\Map_{\Atom_n}(A,B)\longrightarrow\Gen(X_{\leq k-1})(A)\bigr)\\
  &\simeq\fib_\xi\bigl(\Gen(\partial A_e)(A)\longrightarrow\Gen(X_{\leq k-1})(A)\bigr)\\
  &\simeq\fib_\xi\bigl(\Map_{\Atom_n}(A,A_e)\longrightarrow\Gen(X_{\leq k})(A)\bigr)
  \simeq\Map_I(x,t_e),
\end{equations*}
using universality of colimits in $\Spa$ \cite[{Corollary~7.7.3.23, \href{https://kerodon.net/tag/05V5}{Tag\nobreakspace 05V5}}]{Lur18}, Yoneda density on $\Atom_n$ (\lk{theorem.3.3.12}{Theorem\nobreakspace 3.3.12\null }), and the equivalences $\Gen(\partial A_e)(A)\simeq\Gen(A_e)(A)$ and $\Gen(X_{\leq k-1})(A)\simeq\Gen(X_{\leq k})(A)$ for $\dim A<k$.
Hence a map from $F_z$ to $H$ on the base extends across each cone in a contractible space of ways, and the mapping-space pullback reduces to $\Map_{\Fun(D,\Spa)}(\Map_D(x,-),Hj)\simeq H(j(x))$ by the Yoneda lemma.

In both cases the evaluation equivalence is induced, under the Yoneda lemma, by precomposition with the map $\Map_{\mathcal P}(z,-)\to F_z$ sending $\id_z$ to $\id_{pz}$.
Hence this map is an equivalence for every $z$, and $p$ is fully faithful.
Its essential image contains $D$ and the objects $t_e$, so $p$ is an equivalence.
\end{proof}

\begin{definition}[The probe-gluing tower of a $1$-discrete molecule]
\label{def:actnec-probe-gluing-tower}
Let $X\in\Mol_n$ be a $1$-discrete $n$-molecule (\lk{definition.2.6.5}{Definition\nobreakspace 2.6.5\null }) and let $F\in\PSh(\Mol_n^+)$, under \lk{convention.8.7.2}{Convention\nobreakspace 8.7.2\null }.
With $u\colon\mathcal A_F\to\Mol_n^+$ as in \lk{definition.8.7.3}{Definition\nobreakspace 8.7.3\null }, write $\operatorname{dom}\colon\mathcal A_F\to\PSh(\Mol_n^+)_{/F}$ for the functor sending $(F\leftarrow W\to\yo B)$ to $(W\to F)$.
For $0\leq k\leq n$, with $\mathcal I_k(X)$ as in \lk{lemma.8.7.37}{Lemma\nobreakspace 8.7.37\null }, write
\[
  \operatorname{src}_k\colon\mathcal I_k(X)\longrightarrow\Atom_n\longrightarrow\Mol_n^+
\]
for the forgetful projection (\lk{section*.737}{Proposition\nobreakspace 7.2.38\null \nobreakspace\textup{{\textup  {(ii)}}\null }}).
Define $\cS_k(X,F)$ to be the full subcategory of
\[
  \Fun\bigl(\mathcal I_k(X),\mathcal A_F\bigr)
  \mathop{\times}_{\Fun(\mathcal I_k(X),\Mol_n^+)}
  \Fun\bigl(\mathcal I_k(X),\Mol_n^+\bigr)_{\operatorname{src}_k/}
\]
spanned by the pairs $(D,m)$ for which the marking $m\colon\operatorname{src}_k\Rightarrow u\circ D$ is objectwise active and $u\circ D$ sends every morphism to an inert morphism.
Restriction along $\mathcal I_{k-1}(X)\to\mathcal I_k(X)$ defines the \emph{probe-gluing tower} $\cS_0(X,F)\leftarrow\cS_1(X,F)\leftarrow\cdots\leftarrow\cS_n(X,F)$ of $X$.
\end{definition}

The next lemma glues the labelled presentations of such a diagram over every molecule that maps to the skeleton $X_{\leq k}$.
We state it for a diagram of molecules, so that it also glues over the faces of an atom and over the two factors of a composite.

\begin{lemma}[Gluing marked atomic diagrams along inert diagrams]
\label{lem:actnec-atomic-gluing}
Let $X$, $F$, $k$ and $\cS_k(X,F)$ be as in \lk{definition.8.7.38}{Definition\nobreakspace 8.7.38\null }.
Let $L$ be a small $\infty$-category, and let $H\colon L\to(\Mol_n^+)^{\Inert}$ be a diagram with a transformation $\Gen(H)\Rightarrow\const_{\Gen(X_{\leq k})}$ in $\Cpd_n$, inducing functors $v_\ell\colon(\Atom_n)_{/\Gen(H_\ell)}\to\mathcal I_k(X)$ for $\ell\in L$.
Then every $(D,m)\in\cS_k(X,F)$ determines a diagram $B\colon L\to(\Mol_n^+)^{\Inert}$, an objectwise-active transformation $a\colon H\Rightarrow B$, and a diagram $F\leftarrow W\to\yo B$ of labelled augmentations over $L$ with
\[
  \begin{aligned}
    \rho_nB_\ell&\simeq\colim_{x\in(\Atom_n)_{/\Gen(H_\ell)}}\rho_nuD(v_\ell x)&&\text{in }\Catn{n},\\
    W_\ell&\simeq\colim_{x\in(\Atom_n)_{/\Gen(H_\ell)}}\operatorname{dom}D(v_\ell x)&&\text{in }\PSh(\Mol_n^+)_{/F}.
  \end{aligned}
\]
For $x=(A\inertto H_\ell)$, the colimit legs come from a commutative square in $\Mol_n^+$,
\[
  \dg{129}{116.71852pt}{28.1968pt}{28.1968pt}
\]
and a map of labelled augmentations $D(v_\ell x)\to(F\leftarrow W_\ell\to\yo B_\ell)$ over its bottom row.
The construction is functorial in $(D,m)$, natural in $F$ and in restriction along functors $L'\to L$, and depends on $(D,m)$ only through its restrictions along the $v_\ell$.
\end{lemma}
\begin{proof}[prf:actnec-atomic-gluing]
For $n=0$ the categories $\Mol_0^+$ and $\mathcal I_0(X)$ are contractible (\lk{convention.7.1.47}{Convention\nobreakspace 7.1.47\null }), and the constant diagrams on the value of $(D,m)$ have the asserted properties.
Let $n\geq1$.

\emph{Step~1: the realized colimits.}
Let $p\colon E=\int_{\ell\in L}(\Atom_n)_{/\Gen(H_\ell)}\to L$ be the cocartesian fibration of atomic slices, and let $v\colon E\to\mathcal I_k(X)$ be the functor with restrictions $v_\ell$.
By \lk{section*.736}{Proposition\nobreakspace 7.2.38\null \nobreakspace\textup{{\textup  {(i)}}\null }}, the objects $A\inertto H_\ell$ of $E$ define a transformation $\kappa\colon\operatorname{src}_kv\Rightarrow Hp$ with inert components.
Cocartesian transport is left adjoint to the inclusion of the fibre of $p$ over $\ell$ into $E\times_LL_{/\ell}$.
Hence this inclusion is final, and left Kan extension along $p$ is computed by colimits over the fibres.
Let
\[
  \bar a\colon\bar H\Longrightarrow\bar B
  \quad\text{in }\Fun(L,\Catn{n}),
  \qquad
  \bar B_\ell=\colim_{x\in(\Atom_n)_{/\Gen(H_\ell)}}\rho_nuD(v_\ell x),
\]
be the left Kan extension of $\rho_n(mv)\colon\rho_n\operatorname{src}_kv\Rightarrow\rho_nuDv$ along $p$.
Every computad is the colimit of its atoms and $\Free$ preserves colimits, so $\kappa$ induces $\bar H\simeq\rho_nH$ (\lk{theorem.3.3.12}{Theorem\nobreakspace 3.3.12\null }, \lk{lemma.2.1.7}{Lemma\nobreakspace 2.1.7\null }).
The transformation $\bar a$ is objectwise active by \lk{section*.90}{Corollary\nobreakspace 1.2.16\null \nobreakspace\textup{{\textup  {(i)}}\null }}.
Since $uDv$ takes values in inert morphisms, $\bar B$ is the image under $\Free$ of a left Kan extension in $\Cpd_n$ (\lk{theorem.2.6.2}{Theorem\nobreakspace 2.6.2\null }, \lk{lemma.2.1.7}{Lemma\nobreakspace 2.1.7\null }).
Hence $\bar B$ takes values in $\Free_n$, and its transitions and the unit $\rho_nuDv\Rightarrow\bar Bp$ are inert.

\emph{Step~2: the lift to $\Mol_n^+$.}
Let $K=(E\times[1])\amalg_{E\times\{1\}}L$ be the mapping cylinder of $p$, and let $G\colon K\to\Mol_n^+$ be the diagram given by $\kappa$ on $E\times[1]$ and by $H$ on $L$.
The unit of the Kan extension assembles $\rho_n(mv)$ and $\bar a$ into an objectwise-active transformation out of $\rho_nG$.
By \lk{corollary.8.1.8}{Corollary\nobreakspace 8.1.8\null }, applied to $G$ and to its restriction to $E\times\{0\}$, it lifts uniquely up to contractible choice to an objectwise-active transformation out of $G$ whose restriction to $E\times\{0\}$ is $mv$.
Its restriction to $L$ is the transformation $a\colon H\Rightarrow B$, and its components at $E\times[1]$ are the asserted squares.
The bottom rows of these squares and the transitions of $B$ are inert by \lk{lemma.8.1.9}{Lemma\nobreakspace 8.1.9\null }.

\emph{Step~3: the labelled domains.}
Let $W\colon L\to\PSh(\Mol_n^+)_{/F}$ be the left Kan extension of $\operatorname{dom}Dv$ along $p$, which is given by the asserted colimits.
The composites of $\operatorname{dom}D(v_\ell x)\to\yo\bigl(uD(v_\ell x)\bigr)$ with the Yoneda images of the bottom rows are adjoint to the augmentation $W\to\yo B$, and the unit gives the maps $D(v_\ell x)\to(F\leftarrow W_\ell\to\yo B_\ell)$.

Every step applies to diagrams parametrized by $\cS_k(X,F)$, since colimits, active arrows and inert arrows of functors are detected objectwise.
This gives functoriality in $(D,m)$.
Naturality in $L$ follows from the fibre formula and the uniqueness of the lift, and naturality in $F$ holds because the labels enter only through $\PSh(\Mol_n^+)_{/F}$.
\end{proof}

\begin{proposition}[Skeletal recursion for the probe-gluing tower]
\label{prop:actnec-probe-gluing-tower}
Let $X\in\Mol_n$ be a $1$-discrete $n$-molecule and let $F\in\PSh(\Mol_n^+)$.
The $\infty$-categories $\cS_k(X,F)$ of \lk{definition.8.7.38}{Definition\nobreakspace 8.7.38\null } are essentially small, and the following hold naturally in $F$.
\begin{enumerate}[label=\textup{(\roman*)}]
  \item\ilb{item:actnec-probe-gluing-tower-zero}
  The labels at the vertices define an equivalence $\cS_0(X,F)\simeq\Map_{\Spa}(\Gen_0(X),F(J_0^nc_0))$.
  \item\ilb{item:actnec-probe-gluing-tower-gluings}
  Let $0\leq j,k\leq n$, let $M$ be a $j$-molecule with a computad map $\Gen(M)\to\Gen(X_{\leq k})$, and let $s\in\cS_k(X,F)$.
  The diagram that \lk{lemma.8.7.39}{Lemma\nobreakspace 8.7.39\null } assigns to $s$ and $H=J_j^nM$ consists of an active morphism and an object of $\mathcal A_F$,
  \[
    a_M(s)\colon J_j^nM\actto J_j^nB(M,s),
    \qquad
    \bigl(F\longleftarrow W(M,s)\longrightarrow\yo(J_j^nB(M,s))\bigr)\in\mathcal A_F,
  \]
  for a $j$-molecule $B(M,s)$.
  \item\ilb{item:actnec-probe-gluing-tower-step}
  Let $1\leq k\leq n$, and for $e\in\Gen_k(X)$ let $A_e$ be its supporting atom.
  For $s\in\cS_{k-1}(X,F)$, the gluings of~\lk{section*.1065}{\textup{{\textup  {(ii)}}\null }} over the faces $\partial_j^\epsilon A_e$, for $(j,\epsilon)\in I_k$, with the composites $J_j^nc_j\actto J_j^n\partial_j^\epsilon A_e\actto J_j^nB(\partial_j^\epsilon A_e,s)$ as markings, form the boundary diagram $V_k(b_e(s))$ of an object $b_e(s)\in\cB_k(F)$ (\lk{definition.8.7.9}{Definition\nobreakspace 8.7.9\null }).
  With $\partial^{(k)}=(b_e)_{e\in\Gen_k(X)}$ there is a cartesian square
  \[
    \dg{130}{200.86963pt}{31.06367pt}{31.79408pt}
  \]
  The probe in $\mathcal K_k(F)$ underlying the $e$-component of its top row at $(D,m)$ is $\bigl(J_k^nc_k\actto J_k^nA_e\xactto[m]uD(\id_{A_e}),\,D(\id_{A_e})\bigr)$.
  \item\ilb{item:actnec-probe-gluing-tower-restriction}
  Let $h\colon X'\inertto X$ be an inert morphism of $1$-discrete $n$-molecules.
  Precomposition with the functor $\mathcal I_k(X')\to\mathcal I_k(X)$ induced by the computad map $\Gen(h)$ (\lk{theorem.2.6.2}{Theorem\nobreakspace 2.6.2\null }) defines functors $h^*\colon\cS_k(X,F)\to\cS_k(X',F)$ for $0\leq k\leq n$, and these map the square of~\lk{section*.1066}{\textup{{\textup  {(iii)}}\null }} for $X$ to the square for $X'$ over the reindexing of the products along $\Gen_k(h)\colon\Gen_k(X')\to\Gen_k(X)$.
\end{enumerate}
\end{proposition}
\begin{proof}[prf:actnec-probe-gluing-tower]
Write $\cC=\Mol_n^+$, and suppress identity extensions as in \lk{convention.8.6.23}{Convention\nobreakspace 8.6.23\null }.
The category $\cC$ is essentially small (\lk{corollary.3.1.17}{Corollary\nobreakspace 3.1.17\null }, \lk{theorem.7.1.41}{Theorem\nobreakspace 7.1.41\null }), and so are $\cG_n^0$ and $\mathcal A_F$ (\lk{convention.8.7.2}{Convention\nobreakspace 8.7.2\null }).
Hence $\cS_k(X,F)$ is essentially small.
Naturality in $F$ is that of \lk{lemma.8.7.39}{Lemma\nobreakspace 8.7.39\null }.

\emph{Assertion~\lk{section*.1064}{\textup{{\textup  {(i)}}\null }}.}
Only the $0$-atom maps to a computad of dimension zero, so $\mathcal I_0(X)\simeq\Gen_0(X)$ is a space and $\operatorname{src}_0$ is constant at $c_0$ (\lk{theorem.3.3.12}{Theorem\nobreakspace 3.3.12\null }).
Hence $\cS_0(X,F)\simeq\Fun(\Gen_0(X),\mathcal K_0(F))\simeq\Map_{\Spa}(\Gen_0(X),F(J_0^nc_0))$ by \lk{section*.1057}{Lemma\nobreakspace 8.7.35\null \nobreakspace\textup{{\textup  {(iii)}}\null }}.

\emph{Assertion~\lk{section*.1065}{\textup{{\textup  {(ii)}}\null }}.}
The image of $\Mol_j$ in $\Mol_n\simeq\cC^{\Act}$ is a full subcategory and a cosieve (\lk{section*.278}{Theorem\nobreakspace 3.2.3\null \nobreakspace\textup{{\textup  {(iv)}}\null }}, \lk{section*.878}{Proposition\nobreakspace 8.2.36\null \nobreakspace\textup{{\textup  {(ii)}}\null }}, \lk{theorem.7.1.41}{Theorem\nobreakspace 7.1.41\null }), so the target of the active morphism $a_M(s)$ is a $j$-molecule $B(M,s)$.
It remains to show that $W(M,s)\to\yo B(M,s)$ lies in $\cG_n^0$.
We use induction on $j$ and, for fixed $j$, on the generation of $M$ by atoms (\lk{theorem.3.3.7}{Theorem\nobreakspace 3.3.7\null }).
\begin{enumerate}[label=\textup{(\alph*)}]
  \item Let $M$ be an atom, possibly $c_0$.
  Then $\id_M$ is terminal in $(\Atom_n)_{/\Gen(M)}$, so the gluing is the value of $D$ at the image of $\id_M$ in $\mathcal I_k(X)$, which belongs to $\mathcal A_F$.
  \item Let $M$ be an identity extension.
  Then $M$ has the same atomic slice and the same image in $\cC$ as a molecule of dimension $j-1$ (\lk{section*.880}{Proposition\nobreakspace 8.2.36\null \nobreakspace\textup{{\textup  {(iv)}}\null }}), and the claim holds by induction.
  \item Let $M=M_2\circ_rM_1$ be a binary composite along $R=\partial_r^+M_1\simeq\partial_r^-M_2$.
  Apply \lk{lemma.8.7.39}{Lemma\nobreakspace 8.7.39\null } to the inert square $H$ of \lk{construction.7.4.1}{Construction\nobreakspace 7.4.1\null } with corners $R$, $M_1$, $M_2$ and $M$ (\lk{section*.879}{Proposition\nobreakspace 8.2.36\null \nobreakspace\textup{{\textup  {(iii)}}\null }}), which maps to $X_{\leq k}$ through $M$.
  By uniqueness of factorizations, the realization of $H$ is the pushout square of \lk{section*.277}{Theorem\nobreakspace 3.2.3\null \nobreakspace\textup{{\textup  {(iii)}}\null }}, so $\Gen(M)\simeq\Gen(M_1)\amalg_{\Gen(R)}\Gen(M_2)$ (\lk{lemma.8.1.9}{Lemma\nobreakspace 8.1.9\null }, \lk{section*.88}{Proposition\nobreakspace 1.2.15\null \nobreakspace\textup{{\textup  {(vi)}}\null }}).
  By \lk{corollary.8.3.9}{Corollary\nobreakspace 8.3.9\null }, applied in $\Cpd_n$ and in $\PSh(\cC)_{/F}$,
  \begin{equations*}[rL]
    \Gen(B(M,s))&\simeq\Gen(B(M_1,s))\mathop{\amalg}_{\Gen(B(R,s))}\Gen(B(M_2,s)),\\
    W(M,s)&\simeq W(M_1,s)\mathop{\amalg}_{W(R,s)}W(M_2,s).
  \end{equations*}
  Thus the augmentation of $W(M,s)$ is the gluing of the three augmentations over $B(R,s)$, $B(M_1,s)$ and $B(M_2,s)$ along an inert cocone with vertex $B(M,s)$ (\lk{section*.964}{Lemma\nobreakspace 8.6.15\null \nobreakspace\textup{{\textup  {(iii)}}\null }}).
  These three lie in $\cG_n^0$ by induction, hence so does the gluing (\lk{section*.986}{Lemma\nobreakspace 8.7.1\null \nobreakspace\textup{{\textup  {(i)}}\null }}).
\end{enumerate}

\emph{Assertion~\lk{section*.1066}{\textup{{\textup  {(iii)}}\null }}, the square.}
Fix $e\in\Gen_k(X)$ and write $A=A_e$.
Let $\infty$ be the cone point of $I_k^{\triangleright}$, and write $c_f=c_j$ for $f=(j,\epsilon)\in I_k$ and $c_\infty=c_k$.
Factoring the composites $c_f\to c_k\actto A$ gives a diagram $H\colon I_k^{\triangleright}\to\cC^{\Inert}$ with active marks $c_f\actto H_f$, where $H_{(j,\epsilon)}=\partial_j^\epsilon A$ and $H_\infty=A$ (\lk{lemma.1.3.3}{Lemma\nobreakspace 1.3.3\null }, \lk{definition.3.1.10}{Definition\nobreakspace 3.1.10\null }).
The occurrence $A\inertto X_{\leq k}$ maps $\Gen(H)$ to $\Gen(X_{\leq k})$, and it maps the proper faces to $\Gen(X_{\leq k-1})$ because their dimension is less than $k$ (\lk{lemma.2.1.7}{Lemma\nobreakspace 2.1.7\null }).
For $s=(D,m)\in\cS_k(X,F)$, \lk{lemma.8.7.39}{Lemma\nobreakspace 8.7.39\null } assigns to $s$ and $H$ the diagrams
\[
  a\colon H\Longrightarrow B,
  \qquad
  F\longleftarrow W\longrightarrow\yo B
  \qquad\text{over }I_k^{\triangleright},
\]
whose restrictions to $I_k$ depend only on the image of $s$ in $\cS_{k-1}(X,F)$.
By~\lk{section*.1065}{\textup{{\textup  {(ii)}}\null }} they give the probes
\[
  q_f=\bigl(c_f\actto H_f\xactto[a_f]B_f,\;F\longleftarrow W_f\longrightarrow\yo B_f\bigr),
  \qquad f\in I_k^{\triangleright}.
\]
Since $\id_A$ is terminal in $(\Atom_n)_{/\Gen(A)}$, we have $a_\infty=m(\id_A)$ and $(F\leftarrow W_\infty\to\yo B_\infty)=D(\id_A)$.

The probes $q_f$ for $f\in I_k$, with the transitions of $B$ and $W$, form an object of $\mathcal D_k^{\Inert}(F)$ (\lk{definition.8.7.5}{Definition\nobreakspace 8.7.5\null }).
By \lk{lemma.8.7.10}{Lemma\nobreakspace 8.7.10\null }, it is $V_k(b_e(s))$ for an object $b_e(s)\in\cB_k(F)$, which is a functor of the image of $s$ in $\cS_{k-1}(X,F)$.
The cone $(B_f\inertto B_\infty,\;W_f\to W_\infty)_{f\in I_k}$ corresponds to a morphism
\[
  \alpha_\infty\colon V_k(b_e(s))\longrightarrow\operatorname{Bd}_k(q_\infty)
\]
of $\mathcal D_k(F)$ that is an equivalence on targets (\lk{lemma.8.7.8}{Lemma\nobreakspace 8.7.8\null } with $\rho=\id_{\cC}$, $L=I_k$ and $g=g_k$).
The triples $(b_e(s),q_\infty,\alpha_\infty)\in\cE_k(F)$ for $e\in\Gen_k(X)$ define the top row of the square.

\emph{Assertion~\lk{section*.1066}{\textup{{\textup  {(iii)}}\null }}, the pullback.}
Both $\cS_k(X,F)$ and the pullback project to $\cS_{k-1}(X,F)\times\prod_e\mathcal K_k(F)$ by the image in $\cS_{k-1}(X,F)$ and the probes $q_\infty$.
Let $P$ be a small $\infty$-category.
It suffices to compare the spaces of functors from $P$ to the two categories over a fixed functor from $P$ to this product.
Colimits, pullbacks and active--inert factorizations of diagrams indexed by $P$ are computed objectwise, so we omit $P$ from the notation.
By \lk{lemma.8.7.37}{Lemma\nobreakspace 8.7.37\null }, an extension of a marked diagram from $\mathcal I_{k-1}(X)$ to $\mathcal I_k(X)$ is a family of independent extensions from $S_e=(\Atom_n)_{/\Gen(\partial A_e)}$ to $S_e^{\triangleright}$ for $e\in\Gen_k(X)$.
We therefore fix $e$, the pair $(D,m)\in\cS_{k-1}(X,F)$, with diagrams $(B_f)$ and $(W_f)$ over $I_k$ as above, and a probe
\[
  q=\bigl(c_k\xactto[p]B,\;F\longleftarrow W\longrightarrow\yo B\bigr)\in\mathcal K_k(F).
\]
An extension of $(D,m)|_{S_e}$ to $S_e^{\triangleright}$ with probe $q$ at the cone point consists of
\begin{enumerate}[label=\textup{(\arabic*)}]
  \item an active morphism $A\actto B$ under $c_k$ and a cone $uD|_{S_e}\Rightarrow\const_B$ of inert morphisms under the cone $\operatorname{src}_{k-1}|_{S_e}\Rightarrow\const_A$, and
  \item a cone $\operatorname{dom}D|_{S_e}\Rightarrow\const_W$ over $\yo B\times F$.
\end{enumerate}
By \lk{lemma.8.7.8}{Lemma\nobreakspace 8.7.8\null }, as above, a morphism $V_k(b_e(D,m))\to\operatorname{Bd}_k(q)$ that is an equivalence on targets consists of
\begin{enumerate}[label=\textup{(\arabic*$'$)}]
  \item a cone $(B_f)_{f\in I_k}\Rightarrow\const_B$ of inert morphisms under $g_k\Rightarrow\const_B$, and
  \item a cone $(W_f)_{f\in I_k}\Rightarrow\const_W$ over $\yo B\times F$.
\end{enumerate}
We show that restriction along a final functor to $S_e$ identifies~\textup{(1)} with~\textup{(1$'$)} and~\textup{(2)} with~\textup{(2$'$)}, as in the construction of $\alpha_\infty$.

\emph{Targets.}
The data~\textup{(1)} and~\textup{(1$'$)} are fibres of restriction and precomposition maps between categories of active lifts of fixed source diagrams (\lk{notation.8.1.5}{Notation\nobreakspace 8.1.5\null }).
Realization is an equivalence on these categories and detects inert morphisms (\lk{corollary.8.1.8}{Corollary\nobreakspace 8.1.8\null }, \lk{lemma.8.1.9}{Lemma\nobreakspace 8.1.9\null }), so we compute after realization and omit $\rho_n$.
Apply \lk{lemma.3.1.12}{Lemma\nobreakspace 3.1.12\null } to $\partial c_k=\colim_{f\in I_k}c_f$ over $A$.
The supports of its faces are the $H_f$ and its support is $\partial A$ (\lk{definition.3.1.10}{Definition\nobreakspace 3.1.10\null }), so $\Gen(\partial A)\simeq\colim_{f\in I_k}\Gen(H_f)$.
By \lk{corollary.8.3.9}{Corollary\nobreakspace 8.3.9\null }, the functor
\[
  \int_{f\in I_k}(\Atom_n)_{/\Gen(H_f)}\longrightarrow S_e
\]
is final.
Hence $\colim_{S_e}\operatorname{src}_{k-1}\simeq\partial A$ and $\colim_{S_e}uD\simeq\colim_{f\in I_k}B_f$.
Since $A\simeq\partial A\amalg_{\partial c_k}c_k$ (\lk{definition.3.3.1}{Definition\nobreakspace 3.3.1\null }), a functor $A\to B$ under $c_k$ with a cone on $uD|_{S_e}$ as in~\textup{(1)} is the same as a functor $\colim_{f\in I_k}B_f\to B$ under $\partial c_k$, that is, a cone $(B_f)_{f\in I_k}\Rightarrow\const_B$ under $g_k$.
The functor $A\to B$ is active by left cancellation (\lk{section*.86}{Proposition\nobreakspace 1.2.15\null \nobreakspace\textup{{\textup  {(iv)}}\null }}).

It remains to show that the cone on $S_e$ is inert if and only if the cone on $I_k$ is inert.
If the functors $uD(x)\to B$ are inert, they are the supports of the composites $\operatorname{src}_{k-1}(x)\to B$, and their colimit $B_f\to B$ over $(\Atom_n)_{/\Gen(H_f)}$ is inert by \lk{lemma.3.1.12}{Lemma\nobreakspace 3.1.12\null }.
Conversely, every object $x$ of $S_e$ comes from some $(\Atom_n)_{/\Gen(H_f)}$, since $\Gen(\partial A)$ is the colimit of the presheaves $\Gen(H_f)$.
Then $uD(x)\to B$ is the composite of the inert leg $uD(x)\inertto B_f$ with $B_f\to B$.

\emph{Domains.}
Colimits in $\PSh(\cC)_{/F}$ are computed on domains, so the same final functor identifies $\colim_{S_e}\operatorname{dom}D$ with $\colim_{f\in I_k}W_f$, and~\textup{(2)} with~\textup{(2$'$)}.

\emph{Assertion~\lk{section*.1067}{\textup{{\textup  {(iv)}}\null }}.}
Let $e'\in\Gen_k(X')$ and $e=\Gen_k(h)(e')$.
The composite $A_{e'}\inertto X'_{\leq k}\inertto X_{\leq k}$ is inert, and its composite with the mark of $A_{e'}$ is the generator $e$.
By uniqueness of factorizations it is the supporting atom $A_e\inertto X_{\leq k}$ (\lk{proposition.3.3.4}{Proposition\nobreakspace 3.3.4\null }, \lk{section*.88}{Proposition\nobreakspace 1.2.15\null \nobreakspace\textup{{\textup  {(vi)}}\null }}).
Thus the face diagram $H$ of $e$ is that of $e'$, with its map to $\Gen(X_{\leq k})$ composed from $\Gen(H)\to\Gen(X'_{\leq k})$ and $\Gen(h)$.
Since the gluings of \lk{lemma.8.7.39}{Lemma\nobreakspace 8.7.39\null } depend only on the restrictions of $(D,m)$ to the atomic slices of $H$, the $e'$-components of both rows for $X'$ at $h^*(D,m)$ are the $e$-components for $X$ at $(D,m)$.
\end{proof}

\begin{definition}[The gluing functor]
\label{def:actnec-gluing-functor}
Let $X\in\Mol_n$ be a $1$-discrete $n$-molecule and let $F\in\PSh(\Mol_n^+)$, under \lk{convention.8.7.2}{Convention\nobreakspace 8.7.2\null }.
Let $\cK_X(F)$ be the right fibration over $\cJ_{\cG}^{\Act}(X)$ classified by $\Map(-,F)$.
The \emph{gluing functor} $\operatorname{Glue}_F\colon\cS_n(X,F)\to\cK_X(F)$ sends $s$ to the gluing over $M=X$ of \lk{section*.1065}{Proposition\nobreakspace 8.7.40\null \nobreakspace\textup{{\textup  {(ii)}}\null }},
\[
  \operatorname{Glue}_F(s)=\bigl(X\xactto[a_X(s)]B(X,s),\;F\longleftarrow W(X,s)\longrightarrow\yo B(X,s)\bigr).
\]
\end{definition}

\begin{lemma}[Probe gluing computes the necklace functor on $1$-discrete molecules]
\label{lem:actnec-probe-gluing}
Let $X\in\Mol_n$ be a $1$-discrete $n$-molecule and let $F\in\PSh(\Mol_n^+)$, under \lk{convention.8.7.2}{Convention\nobreakspace 8.7.2\null }.
Then the gluing functor of \lk{definition.8.7.41}{Definition\nobreakspace 8.7.41\null } induces an equivalence
\[
  \abs{\operatorname{Glue}_F}\colon\abs{\cS_n(X,F)}\xrightarrow{\ \simeq\ }\abs{\cK_X(F)}\simeq(\NecOp F)(X),
\]
which is natural in $F$ and in inert morphisms $h\colon X'\inertto X$ of $1$-discrete $n$-molecules, acting on $\abs{\cS_n(-,F)}$ by the restrictions $h^*$ of \lk{section*.1067}{Proposition\nobreakspace 8.7.40\null \nobreakspace\textup{{\textup  {(iv)}}\null }}.
\end{lemma}
\begin{proof}[prf:actnec-probe-gluing]
Write $\cC=\Mol_n^+$, and let $\overline{\cK}_X(F)$ be the right fibration over the category $\cJ_{\cG}(X)$ of all generalized probes classified by $\Map(-,F)$, with the full inclusion $i_X\colon\cK_X(F)\hookrightarrow\overline{\cK}_X(F)$.

\emph{Step~1: the restriction functor.}
Let $q=(f\colon X\to B,\;F\leftarrow W\to\yo B)\in\overline{\cK}_X(F)$.
For $x=(A\inertto X)$ in $\mathcal I_n(X)$, let
\[
  A\xactto[m_q(x)]B_x\xinertto B
\]
be the active--inert factorization of $A\inertto X\xrightarrow{f}B$, and set
\[
  \operatorname{Res}_F(q)=(D_q,m_q),
  \qquad
  D_q(x)=\bigl(F\longleftarrow W\mathop{\times}_{\yo B}\yo B_x\longrightarrow\yo B_x\bigr).
\]
The factorizations are functorial in $x$ and $q$ (\lk{lemma.1.3.3}{Lemma\nobreakspace 1.3.3\null }), the transitions $B_x\to B_{x'}$ are inert by right cancellation against the inert morphisms to $B$ (\lk{section*.86}{Proposition\nobreakspace 1.2.15\null \nobreakspace\textup{{\textup  {(iv)}}\null }}, \lk{lemma.8.1.9}{Lemma\nobreakspace 8.1.9\null }), and the pullbacks lie in $\cG_n^0$ (\lk{section*.986}{Lemma\nobreakspace 8.7.1\null \nobreakspace\textup{{\textup  {(i)}}\null }}).
This defines a functor $\operatorname{Res}_F\colon\overline{\cK}_X(F)\to\cS_n(X,F)$, natural in $F$.

\emph{Step~2: $\abs{\operatorname{Res}_F\circ i_X}$ and $\abs{\operatorname{Glue}_F}$ are inverse equivalences.}
We construct natural transformations
\[
  \tau\colon\operatorname{Glue}_F\circ\operatorname{Res}_F\circ i_X\Longrightarrow\id_{\cK_X(F)},
  \qquad
  \eta\colon\id_{\cS_n(X,F)}\Longrightarrow\operatorname{Res}_F\circ i_X\circ\operatorname{Glue}_F.
\]

Let $q=(X\xactto[f]B,\;F\leftarrow W\to\yo B)\in\cK_X(F)$ and $s=\operatorname{Res}_F(q)$.
After realization, $X$ is the colimit of the atoms $A$ over $\mathcal I_n(X)$, and $B(X,s)$ is the colimit of the supports $B_x$ of the composites $A\to B$.
By \lk{lemma.3.1.12}{Lemma\nobreakspace 3.1.12\null }, $B(X,s)\to B$ is the support of the active functor $f$, hence an equivalence under $X$.
This equivalence lifts to $\cC$ (\lk{corollary.8.1.8}{Corollary\nobreakspace 8.1.8\null } for $n\geq1$, \lk{convention.7.1.47}{Convention\nobreakspace 7.1.47\null } for $n=0$), and uniqueness of factorizations identifies the legs $B_x\inertto B(X,s)$ of \lk{lemma.8.7.39}{Lemma\nobreakspace 8.7.39\null } with $B_x\inertto B$.
The projections $W\times_{\yo B}\yo B_x\to W$ form a cone over $\yo B\times F$ and induce $W(X,s)\to W$.
This is the component $\tau_q$.

Let $s=(D,m)\in\cS_n(X,F)$ and $\operatorname{Glue}_F(s)=(X\xactto[a]B,\;F\leftarrow W\to\yo B)$.
By \lk{lemma.8.7.39}{Lemma\nobreakspace 8.7.39\null }, every $x=(A\inertto X)$ has a factorization $A\xactto[m]uD(x)\inertto B$ of $A\inertto X\xactto[a]B$, functorially in $x$.
Uniqueness of factorizations identifies the marked diagram $(uD,m)$ with that of $\operatorname{Res}_F(\operatorname{Glue}_F(s))$.
The colimit legs $\operatorname{dom}D(x)\to W$ over $\yo uD(x)\to\yo B$ induce maps
\[
  \operatorname{dom}D(x)\longrightarrow W\mathop{\times}_{\yo B}\yo uD(x)
\]
over $\yo uD(x)\times F$, and these are the component $\eta_s$.
Groupoid completion sends $\tau$ and $\eta$ to homotopies, so $\abs{\operatorname{Glue}_F}$ and $\abs{\operatorname{Res}_F\circ i_X}$ are inverse equivalences.

\emph{Step~3: naturality in $X$.}
By \lk{theorem.8.3.25}{Theorem\nobreakspace 8.3.25\null } and \lk{section*.3057}{Proposition\nobreakspace A.1.9\null \nobreakspace\textup{{\textup  {(ii)}}\null }}, $i_X$ and the inclusion of the labelled necklace probes of $X$ into $\overline{\cK}_X(F)$ induce equivalences on groupoid completions.
The labelled necklace probes compute $(\NecOp F)(X)$ (\lk{definition.8.3.6}{Definition\nobreakspace 8.3.6\null }), so
\[
  \abs{\cK_X(F)}\xrightarrow[\ \simeq\ ]{\abs{i_X}}\abs{\overline{\cK}_X(F)}\simeq(\NecOp F)(X).
\]
Restricting both inclusions to the active necklace probes shows that this is the equivalence of \lk{corollary.8.3.26}{Corollary\nobreakspace 8.3.26\null }.
Precomposition with morphisms $X'\to X$ makes $\overline{\cK}_{(-)}(F)$ a functor, and the second equivalence is natural in $X$ because it is induced by inclusions that commute with precomposition.
By Step~2, $\abs{i_X}\circ\abs{\operatorname{Glue}_F}$ is inverse to $\abs{\operatorname{Res}_F}$.
It remains to show that $\operatorname{Res}_F$ is natural in inert morphisms $h\colon X'\inertto X$.
For $x'=(A\inertto X')$ in $\mathcal I_n(X')$ with image $x$ in $\mathcal I_n(X)$, the composites of $A$ with $f\circ h$ along $x'$ and with $f$ along $x$ agree.
Hence $\operatorname{Res}_F(q\circ h)$ and $h^*\operatorname{Res}_F(q)$ are given by the same factorizations and the same pullbacks, functorially in $q$ and in composable inert morphisms.
\end{proof}

\begin{lemma}[Realizations of globe boundaries]
\label{lem:actnec-boundary-realization}
Let $n\geq0$, let $F\in\PSh(\Mol_n^+)$, and let $\cE_k(F),\cB_k(F)$ be as in \lk{definition.8.7.9}{Definition\nobreakspace 8.7.9\null }.
For every $1\leq k\leq n$, the canonical map
\[
  \abs{\cB_k(F)}
  \xrightarrow{\ \simeq\ }
  \abs{\cE_{k-1}(F)}\mathop{\times}_{\abs{\cB_{k-1}(F)}}\abs{\cE_{k-1}(F)}
\]
is an equivalence in $\Spa$, naturally in $F$.
\end{lemma}
\begin{proof}[prf:actnec-boundary-realization]
By \lk{section*.1060}{Theorem\nobreakspace 8.7.36\null \nobreakspace\textup{{\textup  {(ii)}}\null }}, $\partial_{k-1}\colon\cE_{k-1}(F)\to\cB_{k-1}(F)$ is a realization fibration.
Applying \lk{definition.8.4.2}{Definition\nobreakspace 8.4.2\null } to the defining pullback $\cB_k(F)=\cE_{k-1}(F)\times_{\cB_{k-1}(F)}\cE_{k-1}(F)$ (\lk{definition.8.7.9}{Definition\nobreakspace 8.7.9\null }) yields the asserted natural equivalence.
\end{proof}

\begin{definition}[Skeletal tower of a $1$-discrete molecule]
\label{def:actnec-skeletal-tower}
Let $n\geq0$ and let $F\in\PSh(\Mol_n^+)$.
Define the \emph{globe-boundary spaces} $\partial\operatorname{Glob}_k(F)\in\Spa$ ($0\leq k\leq n$) recursively by $\partial\operatorname{Glob}_0(F)=\ast$ and
\[
  \partial\operatorname{Glob}_k(F)
  =(\NecOp F)(J_{k-1}^nc_{k-1})\mathop{\times}_{\partial\operatorname{Glob}_{k-1}(F)}(\NecOp F)(J_{k-1}^nc_{k-1})
  \qquad(1\leq k\leq n),
\]
using the identifications $\abs{\cB_k(F)}\simeq\partial\operatorname{Glob}_k(F)$ and $\abs{\cE_k(F)}\simeq(\NecOp F)(J_k^nc_k)$ of \lk{lemma.8.7.43}{Lemma\nobreakspace 8.7.43\null } and \lk{section*.1060}{Theorem\nobreakspace 8.7.36\null \nobreakspace\textup{{\textup  {(ii)}}\null }}.
For every $1$-discrete molecule $X\in\Mol_n$, define its \emph{skeletal tower} $\operatorname{Sk}_0(X,F)\leftarrow\operatorname{Sk}_1(X,F)\leftarrow\cdots\leftarrow\operatorname{Sk}_n(X,F)$ by setting
\[
  \operatorname{Sk}_k(X,F)=\abs{\cS_k(X,F)}
  \qquad(0\leq k\leq n),
\]
where $\cS_0(X,F)\leftarrow\cdots\leftarrow\cS_n(X,F)$ is the probe-gluing tower of \lk{definition.8.7.38}{Definition\nobreakspace 8.7.38\null }.
For $1\leq k\leq n$, the boundary functor $\partial^{(k)}$ of \lk{section*.1066}{Proposition\nobreakspace 8.7.40\null \nobreakspace\textup{{\textup  {(iii)}}\null }} induces $\abs{\partial^{(k)}}\colon\operatorname{Sk}_{k-1}(X,F)\to\prod_{e\in\Gen_k(X)}\abs{\cB_k(F)}\simeq\prod_{e\in\Gen_k(X)}\partial\operatorname{Glob}_k(F)$.
\end{definition}

\begin{theorem}[Cell-limit formula for $1$-discrete molecules]
\label{thm:actnec-cell-limit}
Let $n\geq0$ and let $F\in\PSh(\Mol_n^+)$.
\begin{enumerate}[label=\textup{(\roman*)}]
  \item\ilb{item:actnec-cell-limit-tower}
  For every $1$-discrete $X\in\Mol_n$, the skeletal tower (\lk{definition.8.7.44}{Definition\nobreakspace 8.7.44\null }) satisfies the recursive pullback equivalences
  \[
    \operatorname{Sk}_k(X,F)
    \xrightarrow{\ \simeq\ }
    \operatorname{Sk}_{k-1}(X,F)
     \mathop{\times}_{\prod_{e\in\Gen_k(X)}\partial\operatorname{Glob}_k(F)}
     \prod_{e\in\Gen_k(X)}(\NecOp F)(J_k^nc_k)
    \qquad(1\leq k\leq n),
  \]
  formed along $\abs{\partial^{(k)}}$ and $\prod_{e\in\Gen_k(X)}\abs{\partial_k}$, and there is an equivalence $(\NecOp F)(X)\simeq\operatorname{Sk}_n(X,F)$, naturally in $F$.
  \item\ilb{item:actnec-cell-limit-segal}
  The restriction $(\NecOp F)|_{\Theta_n}$ belongs to $\Seg(\Theta_n)$.
  \item\ilb{item:actnec-cell-limit-detection}
  For every $1$-discrete $X\in\Mol_n$, the comparison $(\NecOp F)(X)\to(\Lseg F)(X)$ is an equivalence whenever $(\NecOp F)(J_k^nc_k)\to(\Lseg F)(J_k^nc_k)$ is an equivalence for every $0\leq k\leq n$.
\end{enumerate}
\end{theorem}
\begin{proof}[prf:actnec-cell-limit]
\emph{Assertion~\lk{section*.1071}{\textup{{\textup  {(i)}}\null }}.}
Each $\Gen_k(X)$ ($1\leq k\leq n$) is finite and discrete (\lk{definition.2.6.5}{Definition\nobreakspace 2.6.5\null }, \lk{section*.321}{Theorem\nobreakspace 3.4.7\null \nobreakspace\textup{{\textup  {(i)}}\null }}).
By \lk{section*.1060}{Theorem\nobreakspace 8.7.36\null \nobreakspace\textup{{\textup  {(ii)}}\null }} and \lk{section*.922}{Lemma\nobreakspace 8.4.5\null \nobreakspace\textup{{\textup  {(ii)}}\null }}, the finite product map $\prod_{e\in\Gen_k(X)}\partial_k\colon\prod_e\cE_k(F)\to\prod_e\cB_k(F)$ is a realization fibration.
Applying \lk{definition.8.4.2}{Definition\nobreakspace 8.4.2\null }, \lk{lemma.8.7.43}{Lemma\nobreakspace 8.7.43\null } and \lk{section*.1060}{Theorem\nobreakspace 8.7.36\null \nobreakspace\textup{{\textup  {(ii)}}\null }} to the cartesian square of \lk{section*.1066}{Proposition\nobreakspace 8.7.40\null \nobreakspace\textup{{\textup  {(iii)}}\null }} gives the displayed recursive pullback equivalence for every $1\leq k\leq n$.
At $k=n$, \lk{lemma.8.7.42}{Lemma\nobreakspace 8.7.42\null } yields $(\NecOp F)(X)\simeq\abs{\cS_n(X,F)}=\operatorname{Sk}_n(X,F)$, naturally in $F$.

\emph{Assertion~\lk{section*.1072}{\textup{{\textup  {(ii)}}\null }}.}
For $n=0$ we have $\Theta_0\simeq\{c_0\}$, and there is nothing to prove (\lk{lemma.3.1.18}{Lemma\nobreakspace 3.1.18\null }, \lk{proposition.7.3.15}{Proposition\nobreakspace 7.3.15\null }).
Let $n\geq1$.
Every globular sum $\theta\in\Theta_n$ is a finite iterated binary composite of identity-extended globes (\lk{proposition.7.3.15}{Proposition\nobreakspace 7.3.15\null }), hence is $0$-discrete and in particular $1$-discrete.
Let $\theta=\theta_2\circ_i\theta_1$ be a binary composite along $c_i$ in $\Theta_n$.
For $0\leq k\leq n$, the inert inclusions $c_i\inertto\theta_r\inertto\theta$ ($r=1,2$) exhibit a pushout of finite sets
\[
  \Gen_k(\theta)\simeq\Gen_k(\theta_2)\mathop{\amalg}_{\Gen_k(c_i)}\Gen_k(\theta_1)
\]
(\lk{section*.277}{Theorem\nobreakspace 3.2.3\null \nobreakspace\textup{{\textup  {(iii)}}\null }}, \lk{lemma.2.1.7}{Lemma\nobreakspace 2.1.7\null }), with $\Gen_k(c_i)=\varnothing$ for $k>i$.
Hence products of copies of a space indexed by these four sets form a pullback square.
In degree zero, \lk{section*.1064}{Proposition\nobreakspace 8.7.40\null \nobreakspace\textup{{\textup  {(i)}}\null }} identifies the restrictions with $\Map_{\Spa}(-,F(J_0^nc_0))$ applied to the vertex pushout, so restriction induces an equivalence $\operatorname{Sk}_0(\theta,F)\simeq\operatorname{Sk}_0(\theta_2,F)\times_{\operatorname{Sk}_0(c_i,F)}\operatorname{Sk}_0(\theta_1,F)$.
For $1\leq k\leq n$, the restrictions map the cartesian square of \lk{section*.1066}{Proposition\nobreakspace 8.7.40\null \nobreakspace\textup{{\textup  {(iii)}}\null }} for $\theta$ to the squares for $\theta_2$, $c_i$ and $\theta_1$, with the products reindexed along the generator maps (\lk{section*.1067}{Proposition\nobreakspace 8.7.40\null \nobreakspace\textup{{\textup  {(iv)}}\null }}).
Thus the pullback equivalences of~\lk{section*.1071}{\textup{{\textup  {(i)}}\null }} for the four molecules are compatible with restriction, and induction on $k$ shows that restriction induces an equivalence
\[
  \operatorname{Sk}_n(\theta,F)\xrightarrow{\ \simeq\ }\operatorname{Sk}_n(\theta_2,F)\mathop{\times}_{\operatorname{Sk}_n(c_i,F)}\operatorname{Sk}_n(\theta_1,F).
\]
Since the equivalence of \lk{lemma.8.7.42}{Lemma\nobreakspace 8.7.42\null } is natural in inert morphisms, the restriction map
\[
  (\NecOp F)(\theta)\xrightarrow{\ \simeq\ }(\NecOp F)(\theta_2)\mathop{\times}_{(\NecOp F)(c_i)}(\NecOp F)(\theta_1)
\]
is an equivalence.
By induction on the globular-sum decomposition of $\theta$, $(\NecOp F)|_{\Theta_n}\in\Seg(\Theta_n)$.

\emph{Assertion~\lk{section*.1073}{\textup{{\textup  {(iii)}}\null }}.}
Set $G=\Lseg F\in\Seg(\Mol_n^+)$ and apply the natural equivalence of~\lk{section*.1071}{\textup{{\textup  {(i)}}\null }} to $F\to G$.
Since $G\in\Seg(\Mol_n^+)$, \lk{section*.897}{Theorem\nobreakspace 8.3.15\null \nobreakspace\textup{{\textup  {(ii)}}\null }} identifies $(\NecOp G)(X)\simeq G(X)$.
In degree zero there are equivalences
\[
  F(J_0^nc_0)\simeq\abs{\cE_0(F)}\simeq(\NecOp F)(J_0^nc_0),
\]
natural in $F$ (\lk{section*.1057}{Lemma\nobreakspace 8.7.35\null \nobreakspace\textup{{\textup  {(iii)}}\null }}, \lk{section*.1060}{Theorem\nobreakspace 8.7.36\null \nobreakspace\textup{{\textup  {(ii)}}\null }}).
If $(\NecOp F)(J_k^nc_k)\to(\NecOp G)(J_k^nc_k)\simeq G(J_k^nc_k)$ is an equivalence for every $0\leq k\leq n$, then the equivalence in degree zero identifies the bases of the two skeletal towers, and induction on $1\leq k\leq n$ shows that $\partial\operatorname{Glob}_k(F)\to\partial\operatorname{Glob}_k(G)$ and $\operatorname{Sk}_k(X,F)\to\operatorname{Sk}_k(X,G)$ are equivalences for every $k$.
At $k=n$, this yields $(\NecOp F)(X)\xrightarrow{\simeq}(\NecOp G)(X)\simeq G(X)=(\Lseg F)(X)$.
\end{proof}

\section{Restriction to globular sums commutes with Segalification}\label{sec:actnec-restriction-segalification}

We prove that for every molecule $U\in\Mol_n^+$, the Segalification of $(\yo U)|_{\Theta_n}$ is the $\Theta_n$-nerve of $\rho_n U$ (\lk{proposition.8.8.22}{Proposition\nobreakspace 8.8.22\null }), so restriction to $\Theta_n$ commutes with Segalification (\lk{corollary.8.8.23}{Corollary\nobreakspace 8.8.23\null }).
Combining this with \lk{theorem.8.7.45}{Theorem\nobreakspace 8.7.45\null } yields the necklace equivalence $(\NecOp F)|_{\Theta_n}\xrightarrow{\simeq}(\Lseg F)|_{\Theta_n}$ (\lk{theorem.8.8.25}{Theorem\nobreakspace 8.8.25\null }).

\begin{lemma}[Segalification on $\Theta_n$ is ordered directional Segalification]
\label{lem:actnec-theta-segalification-directional}
Let $n\geq0$, and let $\delta_n\colon\Delta^{\times n}\to\Theta_n$ be the iterated constant wreath grid functor (\lk{proposition.5.3.7}{Proposition\nobreakspace 5.3.7\null }).
Then there is a natural equivalence
\[
  \delta_n^*\bigl(\Lseg_{\Theta_n}X\bigr)\simeq\Lseg_n\cdots\Lseg_1(\delta_n^*X)
  \qquad\bigl(X\in\PSh(\Theta_n)\bigr).
\]
\end{lemma}
\begin{proof}[prf:actnec-theta-segalification-directional]
For every presheaf $X$ on $\Theta_n$, the grid restriction $\delta_n^*X$ is reduced: a grid with a zero coordinate is independent of every later coordinate (\lk{proposition.5.3.7}{Proposition\nobreakspace 5.3.7\null }).
By \lk{proposition.A.5.5}{Proposition\nobreakspace A.5.5\null }, its ordinary Segal reflection is reduced and is computed by $\Lseg_n\cdots\Lseg_1$.
Since $\Seg^{\mathrm{red}}(\Delta^{\times n})$ is a full subcategory of the Segal objects, this reflection is also $\Lseg_{\Delta^{\times n}}(\delta_n^*X)$ (\lk{notation.5.3.6}{Notation\nobreakspace 5.3.6\null }).
The functor $\delta_n^*$ and the ordinary Segal reflection preserve colimits.
Hence the colimit in the Segal objects of a diagram $\Lseg_{\Delta^{\times n}}(\delta_n^*X_\alpha)$ is the ordinary reflection of $\delta_n^*\colim_\alpha X_\alpha$, which is reduced, and so it is also the colimit in $\Seg^{\mathrm{red}}(\Delta^{\times n})$.
Thus $\Lseg_{\Delta^{\times n}}\circ\delta_n^*$ preserves colimits.
The functor $\delta_n^*\circ\Lseg_{\Theta_n}$ also preserves colimits by the equivalence of \lk{proposition.5.3.7}{Proposition\nobreakspace 5.3.7\null }.
On a representable $y_{\Theta_n}(\theta)$ the two functors agree, because it is Segal and its grid restriction lies in $\Seg^{\mathrm{red}}(\Delta^{\times n})$.
The natural comparison between the two reflects this identification, so it is an equivalence on all presheaves by representable generation (\cite[{Theorem~8.4.2.1, \href{https://kerodon.net/tag/03W2}{Tag\nobreakspace 03W2}}]{Lur18}, \cite[{Definition~8.4.1.15, \href{https://kerodon.net/tag/03VP}{Tag\nobreakspace 03VP}}]{Lur18}).
\end{proof}

\begin{notation}[Globular inclusions, elementary globes, and active-object slices]
\label{not:actnec-globular-inclusions}
Let $n\geq0$.
Write $j_\Theta\colon\Theta_n\hookrightarrow\Mol_n^+$ for the full inclusion of \lk{proposition.7.3.15}{Proposition\nobreakspace 7.3.15\null }, with restriction $j_\Theta^*=(-)|_{\Theta_n}$.
Write $\Ran_{\Theta_n}=(j_\Theta)_*\colon\PSh(\Theta_n)\to\PSh(\Mol_n^+)$ for right Kan extension along $j_\Theta$.
Its restriction to Segal presheaves is described in \lk{corollary.8.8.23}{Corollary\nobreakspace 8.8.23\null }.
For $0\leq k\leq n$, write $\iota_{k,\Theta}^n\colon\Theta_k\hookrightarrow\Theta_n$ for dimension inclusion with left adjoint $\tau_{\leq k}\colon\Theta_n\to\Theta_k$.
Write $\iota_{k,\Seg}^n\colon\Seg(\Theta_k)\hookrightarrow\Seg(\Theta_n)$ for restriction along $\tau_{\leq k}$.
The adjunction identifies it with $(\iota_{k,\Theta}^n)_!^{\PSh}$ on Segal objects.
Truncating the trailing grid factors gives $\tau_{\leq k}\delta_n\simeq\delta_k\pr_{\leq k}$ for the projection $\pr_{\leq k}\colon\Delta^{\times n}\to\Delta^{\times k}$.
Thus $\delta_n^*\iota_{k,\Seg}^n\simeq\pr_{\leq k}^*\delta_k^*$, which is dimension inclusion on complete objects (\lk{section*.54}{Proposition\nobreakspace 1.1.24\null \nobreakspace\textup{{\textup  {(i)}}\null }}).
For $\theta\in\Theta_n$, write $\mathsf{El}(\theta)$ for the full subcategory of $(\Theta_n)^{\Inert}_{/\theta}$ spanned by the elementary globes $c_k\inertto\theta$ ($0\leq k\leq n$), and write $\operatorname{El}_n(\theta)$ for the finite set of elementary $n$-globes $c_n\inertto\theta$ in $\mathsf{El}(\theta)$.
For every $W\in\Mol_n^+$, write
\[
  (\Theta_n)_{/W}^{\mathrm{act\text{-}obj}}\longmono(\Theta_n)_{/W}
\]
for the full subcategory spanned by the active morphisms $\theta\actto W$ (with arbitrary slice morphisms, not necessarily active; in particular, in $(\Theta_n)_{/c_n}^{\mathrm{act\text{-}obj}}\hookrightarrow(\Theta_n)_{/c_n}$, the object $(c_n,\id_{c_n})$ is terminal), and write $(\Theta_n)_{/W}^{\mathrm{non\text{-}act}}\hookrightarrow(\Theta_n)_{/W}$ for the complementary full subcategory spanned by the non-active morphisms $\theta\to W$.
\end{notation}

\begin{notation}[The $\Theta_n$-nerve and generator-component vector of a molecule]
\label{not:actnec-theta-nerve-of-molecule}
Let $n\geq0$ and let $U\in\Mol_n^+$.
Write $\operatorname{N}_U\in\Seg(\Theta_n)$ for the $\Theta_n$-nerve of $\rho_n U$, given by $\operatorname{N}_U(\theta)=\Map(\theta,\rho_n U)$ for $\theta\in\Theta_n$.
Similarly, for every $K\in\Cpd_n$, write $\operatorname{N}_K\in\Seg(\Theta_n)$ for the $\Theta_n$-nerve of $\Free K$.
Define the \emph{positive-dimensional generator-component vector} of $U$ by
\[
  \vec c(U)=\bigl(\#\pi_0\Gen_n(U),\,\#\pi_0\Gen_{n-1}(U),\,\ldots,\,\#\pi_0\Gen_1(U)\bigr)\in\N^n
\]
(\lk{section*.321}{Theorem\nobreakspace 3.4.7\null \nobreakspace\textup{{\textup  {(i)}}\null }}).
\end{notation}

\begin{definition}[Composite molecules, mark component, and uncovered generator components]
\label{def:actnec-uncovered-components}
Let $n\geq2$ and let $U\in\Mol_n$.
We say that $U$ is \emph{composite of intrinsic dimension $n$} if $U$ is not an $n$-atom and $\Gen_n(U)\neq\varnothing$.
For such $U$, write $Z_U=\operatorname{N}_U(c_n)_{p_U}$ for the connected component of the mark $p_U\colon c_n\actto\rho_n U$ in $\operatorname{N}_U(c_n)$.
An \emph{uncovered generator component} of $\Gen(U)$ is a connected component $C_e\subseteq\Gen_d(U)$ ($1\leq d\leq n$) whose inverse image under $\Gen_d(\partial A_a)\to\Gen_d(U)$ is empty for every generator $a$ of dimension greater than $d$, where $A_a\inertto U$ is the supporting atom of $a$ (\lk{proposition.3.3.4}{Proposition\nobreakspace 3.3.4\null }); write $\pi_0\Gen^{\mathrm{top}}(U)$ for the set of uncovered generator components of $\Gen(U)$ and $\dim(e)\in\{1,\ldots,n\}$ for the dimension $d$ of $e\in\pi_0\Gen^{\mathrm{top}}(U)$.
\end{definition}

\begin{construction}[Uncovered-generator multigrading]
\label{con:actnec-uncovered-multigrading}
Let $n\geq2$ and let $U\in\Mol_n$ be composite of intrinsic dimension $n$ (\lk{definition.8.8.4}{Definition\nobreakspace 8.8.4\null }).
Fix $e\in\pi_0\Gen^{\mathrm{top}}(U)$ and put $d=\dim(e)$.
Send $\Gen(U)_{\leq d-1}$ to $\ast$, $C_e$ to $1\in\N$ and the other $d$-components to $0$.
The two $d$-boundaries of each higher generator avoid $C_e$ by uncoveredness.
Thus both have $e$-degree zero by additivity (\lk{lemma.2.4.14}{Lemma\nobreakspace 2.4.14\null }).
The target is constant above $d$ under $\iota_{d,\Seg}^n$ (\lk{notation.8.8.2}{Notation\nobreakspace 8.8.2\null }), so send each higher generator to the corresponding iterated identity of $0$.
These assignments define $\deg_e\colon\operatorname{N}_U\to\iota_{d,\Seg}^n(\Bdeloop{d}\N)$.
Their product is the \emph{uncovered-generator multigrading} in $\Seg(\Theta_n)$:
\[
  \vec{\deg}_U\colon\operatorname{N}_U\longrightarrow\prod_{e\in\pi_0\Gen^{\mathrm{top}}(U)}\iota_{\dim(e),\Seg}^n\bigl(\Bdeloop{\dim(e)}\N\bigr).
\]
\end{construction}

\begin{hypothesis}[Nerve comparison below a molecule]
\label{hyp:actnec-nerve-comparison-below}
Let $n\geq2$ and let $U\in\Mol_n^+$.
We consider the following inductive hypotheses (\lk{notation.8.8.3}{Notation\nobreakspace 8.8.3\null }):
\begin{enumerate}[label=\textup{(\arabic*)}]
  \item\ilb{item:actnec-nerve-comparison-below-dim}
  For every $W\in\Mol_{n-1}^+$, the canonical map $\Lseg_{\Theta_{n-1}}((\yo W)|_{\Theta_{n-1}})\to\operatorname{N}_W$ is an equivalence in $\Seg(\Theta_{n-1})$.
  \item\ilb{item:actnec-nerve-comparison-below-lex}
  For every $W\in\Mol_n^+$ with $\vec c(W)<_{\mathrm{lex}}\vec c(U)$, the canonical map $\Lseg_{\Theta_n}((\yo W)|_{\Theta_n})\to\operatorname{N}_W$ is an equivalence in $\Seg(\Theta_n)$.
\end{enumerate}
\end{hypothesis}

\begin{lemma}[Off-branch collapse in globular sums]
\label{lem:actnec-off-branch-collapse}
Let $n\geq1$, $C\in\Catn{n}$, $\theta\in\Theta_n$, and $e^*\in\operatorname{El}_n(\theta)$.
Write $e^*=\theta_n\inertto\cdots\inertto\theta_1\inertto\theta_0=\theta$ for the nested iterated-suspension branches
\[
  \theta_i=\Sigma^i\bigl([t_i;\omega_{i,1},\ldots,\omega_{i,t_i}]\bigr)
  =\Sigma^{i+1}\omega_{i,t_i}\circ_i\cdots\circ_i\Sigma^{i+1}\omega_{i,1}
  \qquad(0\leq i<n),
\]
with $e^*\inertto\theta_{i+1}=\Sigma^{i+1}\omega_{i,m_i}$.
Let $q_{\theta,e^*}\colon\theta\actto c_n$ be the active collapse collapsing each off-branch summand $\Sigma^{i+1}\omega_{i,m}$ ($0\leq i<n$, $m\neq m_i$) to $c_i$.
Then
\[
  (q_{\theta,e^*})^*\colon\Map(c_n,C)\longmono\Map(\theta,C)
\]
is a monomorphism whose essential image consists of those maps $g\in\Map(\theta,C)$ for which every off-branch restriction $g|_{\Sigma^{i+1}\omega_{i,m}}$ ($0\leq i<n$, $m\neq m_i$) factors through $C_{\leq i}\to C$.
\end{lemma}
\begin{proof}[prf:actnec-off-branch-collapse]
For $T=\Sigma^{i+1}\omega$, the collapse $q_T\colon T\to c_i$ exhibits $c_i$ as $\tau_{\leq i}T$.
Indeed, $q_T=\Sigma^i(\Sigma\omega\to c_0)$ under the common boundary $\partial c_i\simeq\Sigma^i\varnothing$.
In an $i$-category the $i$-fold hom over a fixed globular boundary is a space.
By the suspension--hom adjunction (\lk{section*.337}{Lemma\nobreakspace 4.1.2\null \nobreakspace\textup{{\textup  {(ii)}}\null }}, \lk{proposition.4.1.4}{Proposition\nobreakspace 4.1.4\null }), precomposition with $q_T$ on each such fibre is precomposition with $\Sigma\omega\to c_0$ into that space, an equivalence since $\abs{\Sigma\omega}\simeq c_0$ (\lk{proposition.3.5.1}{Proposition\nobreakspace 3.5.1\null }).
The truncation adjunctions therefore identify $q_T^*\colon\Map(c_i,C)\to\Map(T,C)$ with $\Map(T,C_{\leq i})\to\Map(T,C)$, a monomorphism by \lk{section*.73}{Lemma\nobreakspace 1.1.29\null \nobreakspace\textup{{\textup  {(iv)}}\null }}.

Since $q_{\Sigma^{i+1}\omega_{i,m}}\circ\sigma_i^\pm\simeq\id_{c_i}$, the one-step collapse $q_i\colon\theta_i\actto\theta_{i+1}$ induces $q_i^*\colon\Map(\theta_{i+1},C)\to\Map(\theta_i,C)$ fitting into the cartesian square
\[
  \dg{131}{233.30408pt}{36.9538pt}{33.76387pt}
\]
where the right vertical map restricts to the off-branch summands.
Hence $q_i^*$ is a monomorphism onto maps whose off-branch restrictions factor through $C_{\leq i}$.
Composing $q_{\theta,e^*}=q_{n-1}\circ\cdots\circ q_0$ yields the claim; for every $g$ in the essential image, $q_{\theta,e^*}\circ e^*=\id_{c_n}$ gives the contractibly unique factorization $g\simeq g(e^*)\circ q_{\theta,e^*}$.
\end{proof}

\begin{lemma}[Nerve comparison for identity molecules]
\label{lem:actnec-identity-nerve-comparison}
Let $n\geq2$ and assume \lk{section*.1076}{Hypothesis\nobreakspace 8.8.6\null \nobreakspace\textup{{\textup  {(1)}}\null }}.
For every $X_0\in\Mol_{n-1}^+$, the canonical map $\Lseg_{\Theta_n}((\yo J_{n-1}^nX_0)|_{\Theta_n})\to\operatorname{N}_{J_{n-1}^nX_0}$ is an equivalence in $\Seg(\Theta_n)$.
\end{lemma}
\begin{proof}[prf:actnec-identity-nerve-comparison]
In dimension $r$, write $Y_W=(\yo W)|_{\Theta_r}$ for $W\in\Mol_r^+$, and $Y_W\to\operatorname{N}_W$ for realization (\lk{notation.8.8.2}{Notation\nobreakspace 8.8.2\null }, \lk{notation.8.8.3}{Notation\nobreakspace 8.8.3\null }).
Put $J=J_{n-1}^n$, $i=\iota_{n-1,\Theta}^n$ and $\tau=\tau_{\leq n-1}$ on globular sums, and $\iota=\iota_{n-1,n}$ on categories.
In the wreath description of $\Theta_n$ (\lk{definition.5.3.9}{Definition\nobreakspace 5.3.9\null }), a map into an object of $i\Theta_{n-1}$ has a unique choice of each last-level component.
Hence the unit $a_\theta\colon\theta\to i\tau\theta$ collapses each last-level ordinal to $[0]$ and is the identity on the earlier levels, also for empty lists.
It preserves endpoints, so it is active (\lk{section*.486}{Definition\nobreakspace 5.3.9\null \nobreakspace\textup{{\textup  {(1)}}\null }}, \lk{section*.776}{Proposition\nobreakspace 7.3.15\null \nobreakspace\textup{{\textup  {(iii)}}\null }}).
For $D\in\Catn{n-1}$, precomposition
\[
  a_\theta^*\colon\Map(i\tau\theta,\iota D)\longrightarrow\Map(\theta,\iota D)
\]
is an equivalence.
On globes, $a_\theta$ is the identity below dimension $n$ and $\walkingid\colon c_n\to c_{n-1}$ in dimension $n$, so this follows from \lk{section*.54}{Proposition\nobreakspace 1.1.24\null \nobreakspace\textup{{\textup  {(i)}}\null }} and \lk{section*.55}{Proposition\nobreakspace 1.1.24\null \nobreakspace\textup{{\textup  {(ii)}}\null }}.
The unit takes a binary partition of $\theta$ along $c_s$ (\lk{definition.5.3.1}{Definition\nobreakspace 5.3.1\null }) to the partition of $\tau\theta$ if $s<n-1$, and to the constant diagram at $c_{n-1}$ if $s=n-1$.
In both cases, mapping into $\iota D$ gives a pullback (\lk{proposition.A.3.17}{Proposition\nobreakspace A.3.17\null }).
Splitting until only globes remain proves the claim.

The functor $J$ restricts to $i$ on globular sums, and $\rho_nJX_0\simeq\iota\rho_{n-1}X_0$ (\lk{section*.878}{Proposition\nobreakspace 8.2.36\null \nobreakspace\textup{{\textup  {(ii)}}\null }}, \lk{proposition.5.3.13}{Proposition\nobreakspace 5.3.13\null }).
By \lk{section*.877}{Proposition\nobreakspace 8.2.36\null \nobreakspace\textup{{\textup  {(i)}}\null }} and the cartesian square of \lk{lemma.8.1.6}{Lemma\nobreakspace 8.1.6\null } for $a_\theta$, the maps
\[
  \Map_{\Mol_{n-1}^+}(\tau\theta,X_0)
  \xrightarrow[\ \simeq\ ]{J}\Map_{\Mol_n^+}(i\tau\theta,JX_0)
  \xrightarrow[\ \simeq\ ]{a_\theta^*}\Map_{\Mol_n^+}(\theta,JX_0)
\]
are equivalences, naturally in $\theta$.
So are their realizations, since $\iota$ is fully faithful.
Thus $Y_{JX_0}\to\operatorname{N}_{JX_0}$ is $\tau^*(Y_{X_0}\to\operatorname{N}_{X_0})$, and $\tau^*\simeq i_!$ on presheaves because $\tau\dashv i$.
Maps from $i_!$ of the lower comparison into a Segal object $H$ are maps from the lower comparison into $i^*H$, which is Segal (\lk{section*.521}{Theorem\nobreakspace 5.3.28\null \nobreakspace\textup{{\textup  {(ii)}}\null }}).
By \lk{section*.1076}{Hypothesis\nobreakspace 8.8.6\null \nobreakspace\textup{{\textup  {(1)}}\null }} the lower comparison induces equivalences on these mapping spaces, so $\Lseg_{\Theta_n}Y_{JX_0}\simeq\operatorname{N}_{JX_0}$.
\end{proof}

\begin{lemma}[Atomic right Kan comparison]
\label{lem:actnec-atomic-right-kan}
Let $n\geq2$, assume \lk{section*.1076}{Hypothesis\nobreakspace 8.8.6\null \nobreakspace\textup{{\textup  {(1)}}\null }}, and let $A\in\Mol_n$ be an $n$-atom, so that in particular $\Gen_n(A)\simeq\ast$.
Then the canonical map $\Lseg_{\Theta_n}((\yo A)|_{\Theta_n})\to\operatorname{N}_A$ is an equivalence in $\Seg(\Theta_n)$.
\end{lemma}
\begin{proof}[prf:actnec-atomic-right-kan]
Write $Y_W=(\yo W)|_{\Theta_n}$ for $W\in\Mol_n^+$, and $Y_W\to\operatorname{N}_W$ for realization (\lk{notation.8.8.2}{Notation\nobreakspace 8.8.2\null }, \lk{notation.8.8.3}{Notation\nobreakspace 8.8.3\null }).
Write $C=\rho_nA$ and $B=\partial A$, with profile $\beta\colon\partial c_n\to B$, so that $C\simeq B\amalg_{\partial c_n}c_n$ with top-cell map $p_A\colon c_n\to C$ (\lk{theorem.3.3.3}{Theorem\nobreakspace 3.3.3\null }, \lk{definition.3.3.1}{Definition\nobreakspace 3.3.1\null }).

\emph{Step~1: the non-active part.}
Since $\partial c_n$ has dimension $n-1$, the profile factors through the counit $B_{\leq n-1}\to B$ (\lk{section*.71}{Lemma\nobreakspace 1.1.29\null \nobreakspace\textup{{\textup  {(ii)}}\null }}, \lk{section*.72}{Lemma\nobreakspace 1.1.29\null \nobreakspace\textup{{\textup  {(iii)}}\null }}).
This counit is inert (\lk{corollary.2.4.1}{Corollary\nobreakspace 2.4.1\null }, \lk{theorem.2.6.2}{Theorem\nobreakspace 2.6.2\null }) and $\beta$ is active, so the counit is an equivalence by uniqueness of factorizations.
Hence $B\to C$ is the counit $C_{\leq n-1}\to C$ (\lk{corollary.2.3.24}{Corollary\nobreakspace 2.3.24\null }), which is a monomorphism (\lk{section*.73}{Lemma\nobreakspace 1.1.29\null \nobreakspace\textup{{\textup  {(iv)}}\null }}).

Let $\mathcal D=\operatorname{Occ}^{\mathrm{prop}}(A)$ be the full subcategory of $((\Mol_n^+)^{\Inert})_{/A}$ on the non-equivalences.
An object $j\colon X\inertto A$ of $\mathcal D$ is represented by a substitution span with inserted molecule $X$ and result $A$ (\lk{theorem.7.1.41}{Theorem\nobreakspace 7.1.41\null }, \lk{lemma.7.1.30}{Lemma\nobreakspace 7.1.30\null }).
If $\Gen_n(X)$ were nonempty, the span would be trivial by \lk{section*.663}{Proposition\nobreakspace 7.1.23\null \nobreakspace\textup{{\textup  {(iv)}}\null }}, and $j$ an equivalence.
Thus $X$ is an identity molecule (\lk{proposition.3.2.5}{Proposition\nobreakspace 3.2.5\null }, \lk{section*.877}{Proposition\nobreakspace 8.2.36\null \nobreakspace\textup{{\textup  {(i)}}\null }}), and $\rho_nj$ factors through $B$.

Let $Y_A^{\mathrm{na}}\subseteq Y_A$ consist of the non-active maps.
Every non-active map factors through an object of $\mathcal D$ (\lk{theorem.7.1.41}{Theorem\nobreakspace 7.1.41\null }), so its realization factors through $B$.
Conversely, if the realization of $f\colon\theta\to A$ factors through $B$, it sends the mark of $\theta$ to an identity (\lk{section*.55}{Proposition\nobreakspace 1.1.24\null \nobreakspace\textup{{\textup  {(ii)}}\null }}).
Active maps preserve marks (\lk{definition.3.1.1}{Definition\nobreakspace 3.1.1\null }), and $p_A$ is not an identity (\lk{corollary.3.3.6}{Corollary\nobreakspace 3.3.6\null }), so $f$ is non-active.
Hence $Y_A^{\mathrm{na}}$ is the inverse image of $N_{\Theta_n}(B)$ under realization (\lk{notation.5.3.5}{Notation\nobreakspace 5.3.5\null }), and in particular a subpresheaf.

The canonical map $\colim_{(X\inertto A)\in\mathcal D}Y_X\to Y_A^{\mathrm{na}}$ is an equivalence.
Indeed, let $f\in Y_A^{\mathrm{na}}(\theta)$ have the factorization $\theta\actto X_f\xinertto[j_f]A$.
The fibre over $f$ at $j\colon X\inertto A$ is the space of lifts of $f$ through $j$, which is $\Map_{\mathcal D}(j_f,j)$ by orthogonality and right cancellation.
Colimits of spaces are universal, so the fibre of the colimit over $f$ is $\colim_{\mathcal D}\Map_{\mathcal D}(j_f,-)\simeq\ast$.

The realized diagram is a diagram of computads (\lk{construction.7.1.44}{Construction\nobreakspace 7.1.44\null }, \lk{theorem.2.6.2}{Theorem\nobreakspace 2.6.2\null }).
Its members have no $n$-generators, so its cone to $\Gen(C)$ factors through $\Gen(B)$ (\lk{corollary.2.4.1}{Corollary\nobreakspace 2.4.1\null }, \lk{lemma.2.1.7}{Lemma\nobreakspace 2.1.7\null }).
We claim that $\colim_{\mathcal D}\Gen(X)\to\Gen(B)$ is an equivalence.
By \lk{theorem.3.3.12}{Theorem\nobreakspace 3.3.12\null } we may evaluate at an atom $P$ (\lk{definition.3.3.2}{Definition\nobreakspace 3.3.2\null }).
If $P$ has dimension $n$, both values are empty.
Otherwise $\Gen(B)(P)\simeq\Gen(C)(P)$, whose points are the inert maps $j_P\colon P\inertto A$ (\lk{section*.736}{Proposition\nobreakspace 7.2.38\null \nobreakspace\textup{{\textup  {(i)}}\null }}, \lk{convention.7.2.37}{Convention\nobreakspace 7.2.37\null }).
Each $j_P$ is proper, since $P$ has no $n$-generator and $A$ has one.
As above, the fibre of the colimit over $j_P$ is $\colim_{\mathcal D}\Map_{\mathcal D}(j_P,-)\simeq\ast$.

Segal reflection is a left adjoint (\lk{section*.479}{Lemma\nobreakspace 5.3.4\null \nobreakspace\textup{{\textup  {(i)}}\null }}), so \lk{lemma.8.8.8}{Lemma\nobreakspace 8.8.8\null } and \lk{section*.523}{Theorem\nobreakspace 5.3.28\null \nobreakspace\textup{{\textup  {(iv)}}\null }} give
\[
  \Lseg_{\Theta_n}Y_A^{\mathrm{na}}
  \xrightarrow{\ \simeq\ }\colim^{\Seg(\Theta_n)}_{\mathcal D}\operatorname{N}_X
  \xrightarrow{\ \simeq\ }N_{\Theta_n}(B).
\]
The composite is induced by realization into $B$, because $B\to C$ is a monomorphism.

\emph{Step~2: the active maps.}
For $\theta\in\Theta_n$ we show that postcomposition with $p_A$ is an equivalence from the active maps $\theta\actto c_n$ to the active maps $\theta\actto A$.
The latter form the space
\[
  \fib_{p_A}\bigl(p_\theta^*\colon\Map(\theta,C)\longrightarrow\Map(c_n,C)\bigr)
\]
(\lk{theorem.7.1.41}{Theorem\nobreakspace 7.1.41\null }, \lk{definition.3.1.1}{Definition\nobreakspace 3.1.1\null }).
For $e\in\operatorname{El}_n(\theta)$, let $q_e=q_{\theta,e}\colon\theta\actto c_n$ be the collapse of \lk{lemma.8.8.7}{Lemma\nobreakspace 8.8.7\null }.
We show that this fibre has one contractible component for each $e$, containing $p_Aq_e$.

Let $g\colon\theta\to C$ with $gp_\theta\simeq p_A$.
Starting with $\theta_0=\theta$, suppose given an inert inclusion $\theta_s\inertto\theta$ with $\theta_s=\Sigma^s([t];\omega_1,\ldots,\omega_t)$, $0\leq s<n$ and $g|_{\theta_s}p_{\theta_s}\simeq p_A$.
If $t=0$, then $\theta_s=c_s$ with identity-extended mark, so $p_A$ is an iterated identity, contradicting \lk{corollary.3.3.6}{Corollary\nobreakspace 3.3.6\null }.
If $t=1$, put $\theta_{s+1}=\Sigma^{s+1}\omega_1$.
For $t\geq2$, split the list into two nonempty consecutive blocks.
Their marks compose in direction $s$ to the mark of $\theta_s$ (\lk{section*.483}{Lemma\nobreakspace 5.3.8\null \nobreakspace\textup{{\textup  {(i)}}\null }}, \lk{proposition.4.1.11}{Proposition\nobreakspace 4.1.11\null }), so their images under $g$ compose to $p_A$.
By \lk{definition.2.5.2}{Definition\nobreakspace 2.5.2\null }, one image is an iterated identity of an $s$-cell.
The other image is then $p_A$ by the unit laws (\lk{section*.66}{Proposition\nobreakspace 1.1.28\null \nobreakspace\textup{{\textup  {(iii)}}\null }\nobreakspace\textup{{\textup  {(d)}}\null }}), and it is not an identity.
On the block $\psi$ with identity image, $gp_\psi$ factors through $C_{\leq s}$.
Since $p_\psi$ is active and $C_{\leq s}\to C$ is inert (\lk{corollary.2.4.1}{Corollary\nobreakspace 2.4.1\null }, \lk{theorem.2.6.2}{Theorem\nobreakspace 2.6.2\null }), orthogonality factors $g|_\psi$ through $C_{\leq s}$.
Repeating the split on the other block leaves a single summand $\Sigma^{s+1}\omega_m$, which we take as $\theta_{s+1}$.

At $s=n$, the selected summand is an elementary $n$-globe $e\colon c_n\inertto\theta$, and each discarded summand of level $s$ maps through $C_{\leq s}$.
By \lk{lemma.8.8.7}{Lemma\nobreakspace 8.8.7\null }, $g$ lies in the image of the monomorphism $q_e^*\colon\Map(c_n,C)\to\Map(\theta,C)$.
Since $q_ep_\theta\simeq\id_{c_n}$ (\lk{proposition.5.3.13}{Proposition\nobreakspace 5.3.13\null }), $p_\theta^*$ restricts to an equivalence on this image, so the fibre over $p_A$ there is contractible.
These components are disjoint for distinct $e$.
Indeed, $q_ee=\id_{c_n}$, while for $e'\neq e$ the map $q_ee'$ factors through $c_s$ at the first level $s$ where the choices differ, so $p_Aq_ee'$ is an identity.
If $\theta$ has no elementary $n$-globe, the descent reaches a list with $t=0$, and the fibre is empty.
The same calculation applies to the atom $c_n$, with profile $\id_{\partial c_n}$ and mark $\id_{c_n}$ (\lk{lemma.2.1.9}{Lemma\nobreakspace 2.1.9\null }, \lk{definition.3.3.1}{Definition\nobreakspace 3.3.1\null }), and postcomposition with $p_A$ carries its component $q_e$ to $p_Aq_e$.

\emph{Step~3: attachment.}
Since the globular inclusion is fully faithful, $Y_{c_n}=\yo_{\Theta_n}c_n=N_{\Theta_n}(c_n)$, and by Step~1 its non-active part is $N_{\Theta_n}(\partial c_n)$.
Postcomposition with $p_A$ sends it into $Y_A^{\mathrm{na}}$, since $p_A|_{\partial c_n}$ is $\beta$ followed by $B\to C$.
The square of presheaves
\[
  \dg{132}{115.52698pt}{26.86319pt}{26.86319pt}
\]
is a pushout.
Indeed, at each $\theta$ both right-hand terms are disjoint unions of the left-hand terms and the active maps, and Step~2 identifies the two spaces of active maps.
Both top terms are Segal (\lk{proposition.A.3.17}{Proposition\nobreakspace A.3.17\null }), and by Step~1 the reflection of the left arrow is $N_{\Theta_n}(\beta)$.
By \lk{definition.3.3.1}{Definition\nobreakspace 3.3.1\null } and \lk{section*.941}{Lemma\nobreakspace 8.6.4\null \nobreakspace\textup{{\textup  {(i)}}\null }} with $m=d=n$, base $B$, $E=\ast$ and $\pi(\ast)=\beta$, the attachment legs give an equivalence
\[
  N_{\Theta_n}(B)\mathop{\amalg}_{N_{\Theta_n}(\partial c_n)}N_{\Theta_n}(c_n)\xrightarrow{\ \simeq\ }N_{\Theta_n}(C)
\]
in $\Seg(\Theta_n)$.
These legs induce the canonical map $\Lseg_{\Theta_n}Y_A\to\operatorname{N}_A$, which is therefore an equivalence.
\end{proof}

\begin{lemma}[Zero-degree fibres delete uncovered components]
\label{lem:actnec-zero-degree-fibres}
Let $n\geq2$, let $U\in\Mol_n$ be composite of intrinsic dimension $n$ (\lk{definition.8.8.4}{Definition\nobreakspace 8.8.4\null }), and let $\varnothing\neq S\subseteq\pi_0\Gen^{\mathrm{top}}(U)$.
Let $K^{\setminus S}\subseteq\Gen(U)$ be the subcomputad obtained by deleting the uncovered components in $S$.
Then the map induced by $K^{\setminus S}\hookrightarrow\Gen(U)$ identifies $\operatorname{N}_{K^{\setminus S}}$ with the zero fibre of the $S$-components of $\vec{\deg}_U$ (\lk{construction.8.8.5}{Construction\nobreakspace 8.8.5\null }):
\[
  \operatorname{N}_{K^{\setminus S}}
  \xrightarrow{\ \simeq\ }
  \fib_0\Bigl(\operatorname{N}_U\longrightarrow\prod_{e\in S}\iota_{\dim(e),\Seg}^n\bigl(\Bdeloop{\dim(e)}\N\bigr)\Bigr).
\]
\end{lemma}
\begin{proof}[prf:actnec-zero-degree-fibres]
Put $K=\Gen(U)$, so that $\operatorname{N}_U=\operatorname{N}_K$ (\lk{notation.8.8.3}{Notation\nobreakspace 8.8.3\null }), and let $k\colon K^{\setminus S}\to K$ be the deletion.
The restricted nerve $N_{\Theta_n}$ is fully faithful and a right adjoint (\lk{proposition.A.3.17}{Proposition\nobreakspace A.3.17\null }), and $\iota_{d,\Seg}^n$ extends $\iota_{d,n}$ (\lk{notation.8.8.2}{Notation\nobreakspace 8.8.2\null }).
Hence the $S$-components of $\vec{\deg}_U$ (\lk{construction.8.8.5}{Construction\nobreakspace 8.8.5\null }) are $N_{\Theta_n}(f)$ for a functor $f\colon\Free K\to D=\prod_{e\in S}\iota_{d_e,n}(\Bdeloop{d_e}\N)$, $d_e=\dim(e)$.
Under \lk{section*.213}{Lemma\nobreakspace 2.6.15\null \nobreakspace\textup{{\textup  {(i)}}\null }}, the $e$-coordinate of $f_*\gamma_K(x)$ for $x\in\Gen_j(K)$ is the only point if $j<d_e$; it is $1$ if $j=d_e$ and $x\in C_e$ and $0$ if $j=d_e$ and $x\notin C_e$; and it is $0$, the value $\id_0$ of the construction, if $j>d_e$.
So $f_*\gamma_K(x)=0_j$ exactly when $x$ lies in no component $C_e$ with $e\in S$ and $d_e=j$, that is, when $x$ lies in the image of $\Gen_j(K^{\setminus S})$.
By \lk{lemma.2.6.17}{Lemma\nobreakspace 2.6.17\null }, $\Free K^{\setminus S}\simeq\Free K\times_D\ast$ via $\Free k$.
Applying $N_{\Theta_n}$, which preserves pullbacks and the terminal object, gives $\operatorname{N}_{K^{\setminus S}}\simeq\fib_0\bigl(\operatorname{N}_U\to N_{\Theta_n}D\bigr)$, which is the asserted equivalence.
\end{proof}

\begin{lemma}[Proper occurrences lower the multigrading and top-degree bounds]
\label{lem:actnec-proper-occurrences-lower-multigrading}
Let $n\geq2$ and let $U\in\Mol_n$ be composite of intrinsic dimension $n$ (\lk{definition.8.8.4}{Definition\nobreakspace 8.8.4\null }).
Then:
\begin{enumerate}[label=\textup{(\roman*)}]
  \item\ilb{item:actnec-proper-occurrences-lower}
  Every proper (non-equivalence) inert occurrence $\xi=(S_0\xleftarrow{j_A}A\xactto[t]X)\in\SubSpan_n$ in $\Mol_n^+$ with $\subst(\xi)\simeq U$ (\lk{definition.7.1.3}{Definition\nobreakspace 7.1.3\null }, \lk{construction.7.1.5}{Construction\nobreakspace 7.1.5\null }) satisfies $\vec c(X)<_{\mathrm{lex}}\vec c(U)$, and there exists $b\in\pi_0\Gen^{\mathrm{top}}(U)$ with $\deg_b$ vanishing on the image of $\rho_n(\xi)$ (in particular $\deg_b(\rho_n(\xi)(p_X))=0$ for the mark $p_X$ of $X$).
  \item\ilb{item:actnec-proper-occurrences-bounds}
  We have $\#\pi_0\Gen^{\mathrm{top}}(U)\geq2$, $\deg_e(p_U)\geq1$ for every $e\in\pi_0\Gen^{\mathrm{top}}(U)$, and $\deg_e(p_U)=1$ for every $e\in\Gen_n(U)$.
\end{enumerate}
\end{lemma}
\begin{proof}[prf:actnec-proper-occurrences-lower-multigrading]
\emph{Assertion~\lk{section*.1082}{\textup{{\textup  {(i)}}\null }}.}
Since $\xi$ is proper, its hole inclusion $j_A\colon A\to S_0$ is not an equivalence.
By \lk{lemma.3.4.4}{Lemma\nobreakspace 3.4.4\null }, there exist $1\leq d\leq n$ and a nonempty space $W$ such that $\Gen_d(j_A)$ identifies with the summand inclusion $\Gen_d(A)\to\Gen_d(A)\amalg W$ and, for every $d<k\leq n$, the map $\Gen_k(j_A)$ is an equivalence.
In the substitution pushout (\lk{proposition.7.1.8}{Proposition\nobreakspace 7.1.8\null }, \lk{lemma.2.1.7}{Lemma\nobreakspace 2.1.7\null }), $\Gen_d(X)\to\Gen_d(U)$ identifies with the inclusion into $\Gen_d(X)\amalg W$, and for every $d<k\leq n$ the map $\Gen_k(X)\to\Gen_k(U)$ is an equivalence.
Finiteness of generator components gives $\vec c(X)<_{\mathrm{lex}}\vec c(U)$.
Choose $b\in\pi_0 W$.
Every higher generator comes from $X$, so its boundary support factors through the inert leg from $X$ (\lk{section*.102}{Lemma\nobreakspace 1.3.5\null \nobreakspace\textup{{\textup  {(ii)}}\null }}) and does not contain $b$.
Thus $b$ is uncovered and its degree vanishes on the image of $X$, in particular on $\rho_n(\xi)(p_X)$.

\emph{Assertion~\lk{section*.1083}{\textup{{\textup  {(ii)}}\null }}.}
Every $e\in\Gen_n(U)$ is uncovered and satisfies $\deg_e(p_U)=1$ by \lk{lemma.3.4.3}{Lemma\nobreakspace 3.4.3\null }.
If $\#\Gen_n(U)\geq2$, then $\#\pi_0\Gen^{\mathrm{top}}(U)\geq2$.
If $\Gen_n(U)=\{e_A\}$, then the atomic occurrence $A\inertto U$ is proper because $U$ is composite, so~\lk{section*.1082}{\textup{{\textup  {(i)}}\null }} yields a second uncovered component $b\neq e_A$.
If $\deg_e(p_U)=0$ for some $e\in\pi_0\Gen^{\mathrm{top}}(U)$, then \lk{lemma.8.8.10}{Lemma\nobreakspace 8.8.10\null } factors $p_U$ through the strict subcomputad $K^{\setminus\{e\}}\subsetneq\Gen(U)$, contradicting that $U$ is the support of $p_U$.
\end{proof}

\begin{definition}[Missing-generator and prescribed-image subcategories]
\label{def:actnec-missing-generator-sieves}
Let $n\geq2$ and let $U\in\Mol_n$ be composite of intrinsic dimension $n$ (\lk{definition.8.8.4}{Definition\nobreakspace 8.8.4\null }, \lk{construction.8.8.5}{Construction\nobreakspace 8.8.5\null }).
Define full subcategories of $(\Theta_n)_{/\operatorname{N}_U}$ by
\begin{equations*}[rL]
  \cF_U^{\mathrm{miss}}&=\bigl\{(\theta,g):\exists\,e\in\pi_0\Gen^{\mathrm{top}}(U),\ \deg_e(g(p_\theta))=0\bigr\},\\
  \cF_{Z_U}&=\bigl\{(\theta,g):g(p_\theta)\in Z_U\bigr\},\\
  \cF_U^{\leq Z_U}&=\cF_U^{\mathrm{miss}}\cup\cF_{Z_U}.
\end{equations*}
\end{definition}

\begin{lemma}[Missing-generator sieves and their Segalification]
\label{lem:actnec-missing-sieve-segalification}
Let $n\geq2$ and let $U\in\Mol_n$ be composite of intrinsic dimension $n$, with $\cF_U^{\mathrm{miss}}$ and $\cF_U^{\leq Z_U}$ as in \lk{definition.8.8.12}{Definition\nobreakspace 8.8.12\null }.
Then:
\begin{enumerate}[label=\textup{(\roman*)}]
  \item\ilb{item:actnec-missing-sieve-sieves}
  $\cF_U^{\mathrm{miss}}$ and $\cF_U^{\leq Z_U}$ are sieves in $(\Theta_n)_{/\operatorname{N}_U}$; write $\operatorname{N}_U^{\mathrm{miss}}\subseteq\operatorname{N}_U^{\leq Z_U}\subseteq\operatorname{N}_U$ for the corresponding subpresheaves in $\PSh(\Theta_n)$.
  \item\ilb{item:actnec-missing-sieve-segal}
  The inclusion $\operatorname{N}_U^{\mathrm{miss}}\hookrightarrow\operatorname{N}_U$ induces an equivalence $\Lseg_{\Theta_n}(\operatorname{N}_U^{\mathrm{miss}})\xrightarrow{\simeq}\operatorname{N}_U$ in $\Seg(\Theta_n)$.
\end{enumerate}
\end{lemma}
\begin{proof}[prf:actnec-missing-sieve-segalification]
Put $K=\Gen(U)$ and $E=\pi_0\Gen^{\mathrm{top}}(U)$, a finite set (\lk{section*.321}{Theorem\nobreakspace 3.4.7\null \nobreakspace\textup{{\textup  {(i)}}\null }}).
For $\varnothing\neq S\subseteq E$, put
\[
  D_S=\prod_{e\in S}\iota_{d_e,n}\bigl(\Bdeloop{d_e}\N\bigr),
  \qquad d_e=\dim(e),
\]
and let $f_S\colon\rho_nU\to D_S$ be the functor inducing the $S$-coordinates of $\vec{\deg}_U$ (\lk{construction.8.8.5}{Construction\nobreakspace 8.8.5\null }).
It exists because dimension inclusion agrees on complete objects and the restricted nerve is fully faithful and preserves products (\lk{notation.8.8.2}{Notation\nobreakspace 8.8.2\null }, \lk{proposition.A.3.17}{Proposition\nobreakspace A.3.17\null }).

\emph{Assertion~\lk{section*.1085}{\textup{{\textup  {(i)}}\null }}.}
For $\theta\in\Theta_n$, the mark $p_\theta\colon c_n\to\theta$ is active (\lk{proposition.5.3.13}{Proposition\nobreakspace 5.3.13\null }, \lk{construction.7.1.44}{Construction\nobreakspace 7.1.44\null }).
Since $1\leq d_e\leq n$, the point $0\colon\ast\to D_S$ is inert, and $\Map(c_n,D_S)$ is discrete with $0_n$ the zero tuple (\lk{section*.216}{Lemma\nobreakspace 2.6.15\null \nobreakspace\textup{{\textup  {(iv)}}\null }}, \lk{section*.214}{Lemma\nobreakspace 2.6.15\null \nobreakspace\textup{{\textup  {(ii)}}\null }}).
By orthogonality (\lk{definition.1.2.13}{Definition\nobreakspace 1.2.13\null }, \lk{lemma.1.2.10}{Lemma\nobreakspace 1.2.10\null }), restriction along $p_\theta$ gives an equivalence
\[
  \Map(\theta,\ast)\xrightarrow{\ \simeq\ }\Map(\theta,D_S)\mathop{\times}_{\Map(c_n,D_S)}\{0_n\}.
\]
Hence for $g\colon\theta\to\rho_nU$, the space of factorizations of $f_Sg$ through $0$ is contractible if $\deg_e(g(p_\theta))=0$ for all $e\in S$, and empty otherwise.
Factorizations through $0$ persist under precomposition, so the case of singletons $S$ shows that $\cF_U^{\mathrm{miss}}$ is a sieve.

Let $g(p_\theta)\in Z_U$ and let $u\colon\theta'\to\theta$ be an arrow of $\Theta_n$.
A path $g(p_\theta)\simeq p_U$ lifts $g$ to $\widetilde g\colon\theta\to U$ in $\Mol_n^+$, since $p_U$ is the realization of the active arrow $c_n\actto U$ (\lk{definition.8.8.4}{Definition\nobreakspace 8.8.4\null }, \lk{proposition.7.1.45}{Proposition\nobreakspace 7.1.45\null }).
View $u$ as an arrow of $\Mol_n^+$ (\lk{section*.776}{Proposition\nobreakspace 7.3.15\null \nobreakspace\textup{{\textup  {(iii)}}\null }}), and factor $\widetilde g\,u\,p_{\theta'}$ as $c_n\actto X\xinertto[\xi]U$ (\lk{theorem.7.1.41}{Theorem\nobreakspace 7.1.41\null }).
If $\xi$ is an equivalence, the composite is active and hence is the mark of $U$, because $c_n$ is initial in $\Mol_n$ (\lk{proposition.7.1.42}{Proposition\nobreakspace 7.1.42\null }); realizing gives $gu(p_{\theta'})\in Z_U$.
Otherwise $\xi$ is a proper occurrence, and \lk{section*.1082}{Lemma\nobreakspace 8.8.11\null \nobreakspace\textup{{\textup  {(i)}}\null }} gives $b\in E$ with $\deg_b$ zero on the image of $\rho_n(\xi)$, in particular on $gu(p_{\theta'})$.
Thus $\cF_U^{\leq Z_U}$ is a sieve.
Both conditions are invariant under paths in $\operatorname{N}_U(\theta)$, so the two sieves define subpresheaves given by unions of components.

\emph{Assertion~\lk{section*.1086}{\textup{{\textup  {(ii)}}\null }}.}
Let $I$ be the poset of nonempty subsets of $E$ ordered by reverse inclusion.
Fibres of Segal objects are computed pointwise (\lk{section*.479}{Lemma\nobreakspace 5.3.4\null \nobreakspace\textup{{\textup  {(i)}}\null }}).
Hence for $S\in I$, \lk{lemma.8.8.10}{Lemma\nobreakspace 8.8.10\null } identifies $\operatorname{N}_{K^{\setminus S}}(\theta)$ with the space of maps $g$ with a factorization of $f_Sg$ through $0$, that is, with the union of the components of $\operatorname{N}_U(\theta)$ on which the coordinates in $S$ vanish on the mark.
For $S\supseteq T$, the map of deletions is the inclusion of these subspaces.

We use the following computation twice.
Let $Y$ be a space, and suppose that for each component $C$ of $Y$ we are given a nonempty $A_C\subseteq E$.
Consider the diagram on $I$ of unions of components of $Y$ that contains $C$ at $S$ exactly when $S\subseteq A_C$, with inclusions as transition maps.
It is the diagram
\[
  S\longmapsto\coprod_{C\in\pi_0Y}\Map_I(A_C,S)\times C.
\]
Since $\Map_I(A_C,-)$ is corepresentable, a cone from the summand of $C$ to a constant space $B$ is a map $C\to B$ by the Yoneda lemma.
Hence the colimit of the diagram maps equivalently to $Y$, also when $Y$ is empty.

First, let $Y=\operatorname{N}_U^{\mathrm{miss}}(\theta)$, and let $A_C$ be the nonempty set of coordinates that vanish on $g(p_\theta)$ for $g\in C$.
Presheaf colimits are computed pointwise, so the inclusions give an equivalence
\[
  \colim_{S\in I}^{\PSh(\Theta_n)}\operatorname{N}_{K^{\setminus S}}\xrightarrow{\ \simeq\ }\operatorname{N}_U^{\mathrm{miss}}.
\]
Second, let $Y=\Gen_j(K)$ for $0\leq j\leq n$, with the diagram $\Gen_j(K^{\setminus S})$.
Put $A_C=E\setminus\{e\}$ for the component $C$ of $e\in E$, and $A_C=E$ for every other component.
These sets are nonempty because $\#E\geq2$ (\lk{section*.1083}{Lemma\nobreakspace 8.8.11\null \nobreakspace\textup{{\textup  {(ii)}}\null }}).
Thus $\colim_{S\in I}K^{\setminus S}\to K$ is an equivalence on every generator space (\lk{lemma.2.1.7}{Lemma\nobreakspace 2.1.7\null }), hence an equivalence (\lk{lemma.2.6.1}{Lemma\nobreakspace 2.6.1\null }).

The reflector $\Lseg_{\Theta_n}$ preserves colimits and fixes Segal nerves (\lk{notation.5.3.6}{Notation\nobreakspace 5.3.6\null }).
The map of the statement therefore identifies with
\[
  \colim_{S\in I}^{\Seg(\Theta_n)}\operatorname{N}_{K^{\setminus S}}\longrightarrow\operatorname{N}_K=\operatorname{N}_U,
\]
which is an equivalence by \lk{section*.523}{Theorem\nobreakspace 5.3.28\null \nobreakspace\textup{{\textup  {(iv)}}\null }}.
\end{proof}

\begin{construction}[The distinguished sieve and its bipartite arrow categories]
\label{con:actnec-double-sieve-data}
Let $n\geq2$ and let $U\in\Mol_n$ be composite of intrinsic dimension $n$, with notation as in \lk{notation.8.8.2}{Notation\nobreakspace 8.8.2\null }, \lk{definition.8.8.4}{Definition\nobreakspace 8.8.4\null }, and \lk{lemma.8.8.13}{Lemma\nobreakspace 8.8.13\null }.
Set $M_{Z_U}=\Lseg_{\Theta_n}(\operatorname{N}_U^{\leq Z_U})\in\Seg(\Theta_n)$, equipped with the section $\sigma\colon\operatorname{N}_U\simeq\Lseg_{\Theta_n}(\operatorname{N}_U^{\mathrm{miss}})\to M_{Z_U}$ (\lk{section*.1086}{Lemma\nobreakspace 8.8.13\null \nobreakspace\textup{{\textup  {(ii)}}\null }}) and the retraction $r\colon M_{Z_U}\to\operatorname{N}_U$ induced by $\operatorname{N}_U^{\leq Z_U}\hookrightarrow\operatorname{N}_U$ (satisfying $r\circ\sigma\simeq\id_{\operatorname{N}_U}$).
Partition $\cF_{Z_U}=\cK_{Z_U}\cup\cF_{Z_U}^{\mathrm{dec}}$ into the full subcategory
\[
  \cK_{Z_U}=\bigl\{(\theta,g)\in\cF_{Z_U}:\exists\,e^*\in\operatorname{El}_n(\theta),\ g(e^*)\in Z_U\bigr\}
\]
and its complement $\cF_{Z_U}^{\mathrm{dec}}$.
Similarly, partition $(\Theta_n)_{/U}^{\mathrm{act\text{-}obj}}=\cC_0\cup\cC_1$ into the full subcategory
\[
  \cC_0=\bigl\{(\theta,f)\in(\Theta_n)_{/U}^{\mathrm{act\text{-}obj}}:\exists\,e^*\in\operatorname{El}_n(\theta),\ (\rho_n f)(e^*)\simeq p_U\bigr\}
\]
and its complement $\cC_1$.
For a category $\cD$, write $(\operatorname{ev}_0,\operatorname{ev}_1)\colon\Fun([1],\cD)\to\cD\times\cD$ for evaluation at the source and target.
Using this map for each pullback, define
\begin{equations*}[rL]
  B'_{Z_U}&=(\cK_{Z_U}\times\cF_{Z_U}^{\mathrm{dec}})
      \mathop{\times}_{\cF_{Z_U}\times\cF_{Z_U}}\Fun([1],\cF_{Z_U}),\\
  B'&=(\cC_0\times\cC_1)
      \mathop{\times}_{((\Theta_n)_{/U}^{\mathrm{act\text{-}obj}})^{\times2}}
      \Fun\bigl([1],(\Theta_n)_{/U}^{\mathrm{act\text{-}obj}}\bigr),\\
  P_0&=\partial c_n\mathop{\amalg}_{\partial c_n\times\abs{B'}}\bigl(yc_n\times\abs{B'}\bigr).
\end{equations*}
\end{construction}

\begin{lemma}[Maps into $\rho_n U$ with both marks in $Z_U$ are truncated off the branch]
\label{lem:actnec-degree-truncation}
Let $n\geq2$ and let $U\in\Mol_n$ be composite of intrinsic dimension $n$ (\lk{definition.8.8.4}{Definition\nobreakspace 8.8.4\null }).
Let $0\leq i<n$, let $\theta=\theta'\circ_i\psi$ or $\theta=\psi\circ_i\theta'$ in $\Theta_n$, and let $g\in\operatorname{N}_U(\theta)$ satisfy $g(p_{\theta'}),g(p_\theta)\in Z_U$.
Then $g|_\psi\colon\psi\to\rho_n U$ factors contractibly uniquely through $(\rho_n U)_{\leq i}\simeq\Free(\Gen(U)_{\leq i})$ (\lk{corollary.2.4.1}{Corollary\nobreakspace 2.4.1\null }).
\end{lemma}
\begin{proof}[prf:actnec-degree-truncation]
We argue by descending induction on $d=n,n-1,\ldots,i+1$, assuming that $g|_\psi$ factors through $(\rho_n U)_{\leq d}$ via $\overline{g|_\psi}\colon\tau_{\leq d}(\psi)\to(\rho_n U)_{\leq d}$ (for $d=n$ this holds trivially).
Since $g(p_\theta)$ and $g(p_{\theta'})$ lie in the same connected component $Z_U$, their $d$-sources (with the convention $\partial_n^-=\id$ at $d=n$) have equal unweighted $d$-degree (\lk{notation.2.4.17}{Notation\nobreakspace 2.4.17\null }, \lk{lemma.2.4.16}{Lemma\nobreakspace 2.4.16\null }).
For $i<d$, the $d$-source of the $i$-composite is the $i$-composite of the $d$-sources in the same order (\lk{section*.62}{Proposition\nobreakspace 1.1.28\null \nobreakspace\textup{{\textup  {(iii)}}\null }}).
Additivity of degree (\lk{lemma.2.4.16}{Lemma\nobreakspace 2.4.16\null }) gives
\[
  \deg_d\bigl(\partial_d^-g(p_\theta)\bigr)
   =
  \deg_d\bigl(\partial_d^-g(p_{\theta'})\bigr)
   +
  \deg_d\bigl(\partial_d^-g(p_\psi)\bigr).
\]
The last summand is $\deg_d(\overline{g|_\psi}(p_{\tau_{\leq d}(\psi)}))$ by the induction hypothesis.
Equality of the first two degrees forces that summand to vanish.
By \lk{section*.186}{Lemma\nobreakspace 2.4.16\null \nobreakspace\textup{{\textup  {(iii)}}\null }} and \lk{lemma.3.4.3}{Lemma\nobreakspace 3.4.3\null }, this summand is the sum of the nonnegative $d$-degrees of the images of the elementary $d$-globes of $\tau_{\leq d}(\psi)$.
Each of these images therefore has degree zero, so it is an identity and factors through $c_{d-1}$ (\lk{lemma.2.5.1}{Lemma\nobreakspace 2.5.1\null }, \lk{section*.60}{Proposition\nobreakspace 1.1.28\null \nobreakspace\textup{{\textup  {(i)}}\null }}).
The images of the lower globes factor through $(\rho_n U)_{\leq d-1}$ by \lk{section*.72}{Lemma\nobreakspace 1.1.29\null \nobreakspace\textup{{\textup  {(iii)}}\null }}.
The space of factorizations of $\overline{g|_\psi}$ through $(\rho_n U)_{\leq d-1}$ is the limit of the spaces of factorizations on the globes of $\tau_{\leq d}(\psi)$, each of which is contractible (\lk{section*.73}{Lemma\nobreakspace 1.1.29\null \nobreakspace\textup{{\textup  {(iv)}}\null }}).
Hence $\overline{g|_\psi}$ factors contractibly uniquely through $(\rho_n U)_{\leq d-1}$.
\end{proof}

\begin{lemma}[Cuts of globular sums]
\label{lem:actnec-globular-cuts}
Let $n\geq1$.
\begin{enumerate}[label=\textup{(\roman*)}]
  \item\ilb{item:actnec-globular-cuts-decomposition}
  Every inert morphism $u\colon\theta'\inertto\theta$ of $\Theta_n$ is a composite of inert inclusions of the form $\theta'\inertto\psi\circ_i\theta'$ or $\theta'\inertto\theta'\circ_i\psi$, with $0\leq i<n$ and $\psi\in\Theta_n$.
  \item\ilb{item:actnec-globular-cuts-truncation}
  For $0\leq i<n$, $\psi\in\Theta_n$ and $\epsilon\in\{-,+\}$, the face inclusion $\partial_i^\epsilon\psi\inertto\psi$ induces an equivalence $\tau_{\leq i}\partial_i^\epsilon\psi\simeq\tau_{\leq i}\psi$.
  \item\ilb{item:actnec-globular-cuts-retraction}
  Let $u\colon\theta'\inertto\theta$ be an inclusion as in~\lk{section*.1089}{\textup{{\textup  {(i)}}\null }}, and let $\alpha\colon D\inertto\psi$ be the face along which $\psi$ is glued, namely $D=\partial_i^-\psi$ if $\theta=\psi\circ_i\theta'$ and $D=\partial_i^+\psi$ if $\theta=\theta'\circ_i\psi$.
  Then there is an active morphism $r\colon\theta\actto\theta'$ with $ru=\id_{\theta'}$ and $rp_\theta\simeq p_{\theta'}$, whose restriction to $\psi$ is a morphism $h\colon\psi\to D$ with $h\alpha=\id_D$ followed by the inclusion of $D$ into $\theta'$.
\end{enumerate}
\end{lemma}
\begin{proof}[prf:actnec-globular-cuts]
Write $\theta=[m](T_1,\ldots,T_m)$.
For $0<i<n$, the $i$-faces of $\theta$ are the lists $[m](\partial_{i-1}^\epsilon T_1,\ldots,\partial_{i-1}^\epsilon T_m)$ (\lk{section*.490}{Lemma\nobreakspace 5.3.12\null \nobreakspace\textup{{\textup  {(ii)}}\null }}).
For two lists with matching $i$-faces, $i$-composition is entrywise $(i-1)$-composition.
Indeed, the pushout of the lists along the common face is the $0$-composite of the pushouts of their suspended entries, since both colimits glue the same entries along the same vertices, and the marks agree by interchange in the strict globular sum (\lk{notation.1.1.12}{Notation\nobreakspace 1.1.12\null }, \lk{section*.483}{Lemma\nobreakspace 5.3.8\null \nobreakspace\textup{{\textup  {(i)}}\null }}, \lk{proposition.4.1.11}{Proposition\nobreakspace 4.1.11\null }, \lk{section*.277}{Theorem\nobreakspace 3.2.3\null \nobreakspace\textup{{\textup  {(iii)}}\null }}).

\emph{Assertion~\lk{section*.1089}{\textup{{\textup  {(i)}}\null }}.}
By \lk{section*.487}{Definition\nobreakspace 5.3.9\null \nobreakspace\textup{{\textup  {(2)}}\null }}, $u$ selects an interval of the outer list of $\theta$ and inert inclusions into the entries of this interval.
First enlarge these entries one at a time, and then add the omitted outer entries by $0$-composites.
By induction on $n$, a cut in direction $i-1$ of a single entry gives a cut in direction $i$ of the whole list, with identity extensions of the matching $(i-1)$-faces in the other entries, and the composition formula identifies the induced inclusion with the enlargement.
An interval of length zero is a vertex and needs only $0$-composites.

\emph{Assertion~\lk{section*.1090}{\textup{{\textup  {(ii)}}\null }}.}
For $i=0$ this is \lk{section*.326}{Proposition\nobreakspace 3.5.1\null \nobreakspace\textup{{\textup  {(ii)}}\null }}.
For $i>0$ we induct on $i$, using the face formula.
The left adjoint $\tau_{\leq i}$ preserves the gluing at vertices, and $\tau_{\leq i}\Sigma T\simeq\Sigma\tau_{\leq i-1}T$, since for fixed endpoints in an $i$-category, maps from $\Sigma T$ are maps from $T$ into an $(i-1)$-category (\lk{section*.337}{Lemma\nobreakspace 4.1.2\null \nobreakspace\textup{{\textup  {(ii)}}\null }}, \lk{section*.54}{Proposition\nobreakspace 1.1.24\null \nobreakspace\textup{{\textup  {(i)}}\null }}).
The induction hypothesis applies to each entry, and for an empty list the face inclusion is the identity.

\emph{Assertion~\lk{section*.1091}{\textup{{\textup  {(iii)}}\null }}.}
Since $D$ has dimension $i$, the truncation unit of $\psi$ followed by the inverse of $\tau_{\leq i}\alpha$ is a morphism $h\colon\psi\to D$ with $h\alpha=\id_D$, by~\lk{section*.1090}{\textup{{\textup  {(ii)}}\null }}.
The cell $hp_\psi$ is the iterated identity of $p_D$, since its face on the side of $D$ is $p_D$ and $D$ is constant above dimension $i$.
Gluing $h$ and $\id_{\theta'}$ along $D$ (\lk{section*.277}{Theorem\nobreakspace 3.2.3\null \nobreakspace\textup{{\textup  {(iii)}}\null }}) gives $r\colon\theta\to\theta'$ with $ru=\id_{\theta'}$ and $rp_\theta\simeq p_{\theta'}$ by the unit laws (\lk{section*.66}{Proposition\nobreakspace 1.1.28\null \nobreakspace\textup{{\textup  {(iii)}}\null }\nobreakspace\textup{{\textup  {(d)}}\null }}).
It is a morphism of globular sums, active by \lk{proposition.5.3.13}{Proposition\nobreakspace 5.3.13\null }.
\end{proof}

\begin{lemma}[Colimits of diagrams that vanish on a cosieve]
\label{lem:actnec-cosieve-vanishing-colimits}
Let $\cD$ be an $\infty$-category with small colimits and a zero object $0$, let $H$ be a small $\infty$-category, let $I\subseteq H$ be a full subcategory closed under sources of arrows, and let $D\subseteq H$ be the full subcategory on the other objects.
Put
\[
  B=I\mathop{\times}_H\Fun([1],H)\mathop{\times}_HD,
\]
with source projection $\operatorname{ev}_0\colon B\to I$.
If $V\colon H\to\cD$ takes zero values on $D$, then there is a pushout
\[
  \colim_HV\simeq\Bigl(\colim_IV\Bigr)\mathop{\amalg}_{\colim_B\operatorname{ev}_0^*V}0.
\]
\end{lemma}
\begin{proof}[prf:actnec-cosieve-vanishing-colimits]
Let $i\colon I\to H$ and $j\colon D\to H$ be the inclusions, and put $G=i_!i^*V$.
Since $i$ is fully faithful, $G|_I\simeq V|_I$.
No arrow goes from $D$ to $I$, so $j_!j^*G$ takes initial, that is zero, values on $I$, and $j_!j^*G|_D\simeq G|_D$ since $j$ is fully faithful.
Checking on $I$ and on $D$ separately, the counits give an equivalence
\[
  G\mathop{\amalg}_{j_!j^*G}0\xrightarrow{\ \simeq\ }V.
\]
Taking colimits gives the asserted pushout with $\colim_HG\simeq\colim_IV$ and $\colim_Hj_!j^*G\simeq\colim_DG|_D$.
At $d\in D$, $G(d)$ is the colimit of $V$ over the arrows $a\to d$ with $a\in I$, that is, over the fibre of $\operatorname{ev}_1\colon B\to D$ at $d$.
This fibre is final in the category of triangles $a\to d'\to d$ with $a\in I$ and $d'\in D$, since its inclusion has composition as a left adjoint (\lk{section*.3052}{Proposition\nobreakspace A.1.3\null \nobreakspace\textup{{\textup  {(i)}}\null }}).
Hence $G|_D$ is the left Kan extension of $\operatorname{ev}_0^*V$ along $\operatorname{ev}_1$, and $\colim_DG|_D\simeq\colim_B\operatorname{ev}_0^*V$.
\end{proof}

\begin{proposition}[Double sieve--cosieve pushouts and comparison fibre]
\label{prop:actnec-double-sieve-pushouts}
Let $n\geq2$, let $U\in\Mol_n$ be composite of intrinsic dimension $n$, and use the data of \lk{construction.8.8.14}{Construction\nobreakspace 8.8.14\null }.
For assertions~\lk{section*.1095}{\textup{{\textup  {(ii)}}\null }} and~\lk{section*.1096}{\textup{{\textup  {(iii)}}\null }}, assume also \lk{section*.1077}{Hypothesis\nobreakspace 8.8.6\null \nobreakspace\textup{{\textup  {(2)}}\null }}.
Then:
\begin{enumerate}[label=\textup{(\roman*)}]
  \item\ilb{item:actnec-double-sieve-pushouts-sieve}
  For every $(\theta,g)\in\cK_{Z_U}$, the elementary $n$-globe $e^*\in\operatorname{El}_n(\theta)$ with $g(e^*)\in Z_U$ is unique, $\cK_{Z_U}$ is a sieve in $\cF_{Z_U}$ with $\cK_{Z_U}\simeq(\Theta_n)_{/c_n}^{\mathrm{act\text{-}obj}}\times Z_U$ via $\pi_{Z_U}(\theta,g)=g(e^*)$, and $\cF_{Z_U}^{\mathrm{dec}}$ is the complementary cosieve.
  \item\ilb{item:actnec-double-sieve-pushouts-pushouts}
  Putting $q_{Z_U}=\pi_{Z_U}\circ\abs{\pr_0}\colon\abs{B'_{Z_U}}\to Z_U$ and $P_{Z_U}=(\partial c_n\times Z_U)\amalg_{\partial c_n\times\abs{B'_{Z_U}}}(yc_n\times\abs{B'_{Z_U}})$, there are pushout squares in $\Seg(\Theta_n)_{/\operatorname{N}_U}$,
  \[
    \dg{133}{122.73758pt}{28.64088pt}{28.64088pt}
    \qquad\qquad
    \dg{134}{149.61395pt}{29.71779pt}{29.71779pt}
  \]
  where $yc_n\times\abs{B'_{Z_U}}\to\operatorname{N}_U$ factors through $q_{Z_U}\colon\abs{B'_{Z_U}}\to Z_U\to\operatorname{N}_U(c_n)$ and $yc_n\times\abs{B'}\to\operatorname{N}_U$ is constant at $p_U\in Z_U$.
  \item\ilb{item:actnec-double-sieve-pushouts-fibre}
  There is a canonical equivalence $\abs{B'}\simeq\fib_{p_U}(q_{Z_U}\colon\abs{B'_{Z_U}}\to Z_U)$.
\end{enumerate}
\end{proposition}
\begin{proof}[prf:actnec-double-sieve-pushouts]
Write $N=\operatorname{N}_U$, $Z=Z_U$, $\cF=\cF_{Z_U}$, $\cK=\cK_{Z_U}$, $\pi=\pi_{Z_U}$, $J=(\Theta_n)_{/c_n}^{\mathrm{act\text{-}obj}}$, $\cC=(\Theta_n)_{/U}^{\mathrm{act\text{-}obj}}$, $X=(\yo U)|_{\Theta_n}$ and $E=\pi_0\Gen^{\mathrm{top}}(U)$.
Only Step~4 uses \lk{section*.1077}{Hypothesis\nobreakspace 8.8.6\null \nobreakspace\textup{{\textup  {(2)}}\null }}.

\emph{Step~1: assertion~\lk{section*.1094}{\textup{{\textup  {(i)}}\null }}.}
By \lk{section*.1083}{Lemma\nobreakspace 8.8.11\null \nobreakspace\textup{{\textup  {(ii)}}\null }}, $\cF$ and $\cF_U^{\mathrm{miss}}$ are disjoint (\lk{definition.8.8.12}{Definition\nobreakspace 8.8.12\null }).
Hence a restriction of an object of $\cF$ that restricts further to an object of $\cF$ lies in $\cF$: it lies in the sieve $\cF_U^{\leq Z_U}$, and not in the sieve $\cF_U^{\mathrm{miss}}$ (\lk{section*.1085}{Lemma\nobreakspace 8.8.13\null \nobreakspace\textup{{\textup  {(i)}}\null }}).

Let $x=(\theta,g)\in\cK$, with $e^*$ as in \lk{construction.8.8.14}{Construction\nobreakspace 8.8.14\null }.
For each $n$-generator $b$ of $U$,
\[
  1=\deg_b\bigl(g(p_\theta)\bigr)=\sum_{e\in\operatorname{El}_n(\theta)}\deg_b\bigl(g(e)\bigr),
  \qquad
  \deg_b\bigl(g(e^*)\bigr)=1.
\]
Indeed, the mark of $\theta$ composes the suspended entries of each list recursively, with an identity for an empty list, so that each elementary $n$-globe occurs once (\lk{section*.483}{Lemma\nobreakspace 5.3.8\null \nobreakspace\textup{{\textup  {(i)}}\null }}, \lk{proposition.4.1.11}{Proposition\nobreakspace 4.1.11\null }), and we may apply \lk{section*.184}{Lemma\nobreakspace 2.4.16\null \nobreakspace\textup{{\textup  {(i)}}\null }} with the indicator of $b$ as weight and \lk{section*.1083}{Lemma\nobreakspace 8.8.11\null \nobreakspace\textup{{\textup  {(ii)}}\null }}.
Since $\Gen_n(U)\neq\varnothing$, $e^*$ is unique.
In the nested lists of \lk{lemma.8.8.7}{Lemma\nobreakspace 8.8.7\null }, remove the end entries one at a time on either side of the entry containing $e^*$, and then descend into that entry.
Every intermediate restriction restricts further along $e^*$ to $(c_n,g(e^*))\in\cF$, so it lies in $\cF$ by the preceding paragraph.
Each removal is a cut in direction $i$ of an $i$-fold suspended list, so \lk{lemma.8.8.15}{Lemma\nobreakspace 8.8.15\null } factors the removed summand through $(\rho_nU)_{\leq i}$.
By \lk{lemma.8.8.7}{Lemma\nobreakspace 8.8.7\null },
\[
  g\simeq zq_x,
  \qquad
  z=g(e^*),
  \qquad
  q_x=q_{\theta,e^*}\colon\theta\actto c_n,
\]
and $q_x^*$ is a monomorphism on maps into $\rho_nU$.

An active map $\theta\actto c_n=[1](c_{n-1})$ selects the unique jump of its outer map to $[1]$ and an active map to $c_{n-1}$ in that entry (\lk{definition.5.3.9}{Definition\nobreakspace 5.3.9\null }).
By iteration, the active maps $\theta\actto c_n$ are the collapses $q_{\theta,e}$ for $e\in\operatorname{El}_n(\theta)$.
A non-active map to $c_n$ factors through a proper face, since a proper inert map into a globe selects a vertex or suspends a proper inert map into the preceding globe (\lk{lemma.5.3.11}{Lemma\nobreakspace 5.3.11\null }).
It therefore sends the mark to an identity in dimension $n$.
Let $u\colon(\theta',g')\to x$ be an arrow of $\cF$.
Since $g'(p_{\theta'})$ has $b$-degree one, $q_xu$ is active, so $q_xu=q_{\theta',e'}$ with $g'(e')\simeq z\in Z$.
Hence $(\theta',g')\in\cK$ and $q_xu=q_{(\theta',g')}$, which proves~\lk{section*.1094}{\textup{{\textup  {(i)}}\null }}.

The functor $J\times Z\to\cK$ sending $(q,z)$ to $(\operatorname{dom}q,zq)$ is essentially surjective by the above.
Over $u\colon\theta'\to\theta$, the space of maps from $(\theta',z'q')$ to $(\theta,zq)$ is empty unless $qu=q'$.
In that case it is the space of paths $z'q'\simeq zq'$, that is, of paths $z'\simeq z$ in $Z$, because $(q')^*$ is a monomorphism and $Z$ is a component.
Hence $J\times Z\simeq\cK$, under which $\pi$ is the projection.
In particular, $s(z)=(c_n,z)$ defines a section $s$ of $\pi$, and the maps $q_x$ form a natural transformation $\id_{\cK}\Rightarrow s\pi$, induced by the terminal object of $J$.

\emph{Step~2: lifts over $\cF$.}
Realization $X\to N$ induces a right fibration $\Phi_U\colon(\Theta_n)_{/U}\to(\Theta_n)_{/N}$, whose fibre $W(x)$ over $x=(\theta,g)$ is the fibre of $X(\theta)\to N(\theta)$ at $g$.
An active map preserves the mark, and a non-active map factors through a proper inert occurrence and hence lies over $\cF_U^{\mathrm{miss}}$ (\lk{theorem.7.1.41}{Theorem\nobreakspace 7.1.41\null }, \lk{section*.1082}{Lemma\nobreakspace 8.8.11\null \nobreakspace\textup{{\textup  {(i)}}\null }}).
Thus the inverse images of $\cF$ and of $\cF_U^{\mathrm{miss}}$ are $\cC$ and the non-active maps.
For $x\in\cF$,
\[
  W(x)\simeq\operatorname{Path}_Z\bigl(g(p_\theta),p_U\bigr),
\]
since an active map is a functor with a path between the marks (\lk{definition.3.1.1}{Definition\nobreakspace 3.1.1\null }, \lk{definition.2.1.5}{Definition\nobreakspace 2.1.5\null }).
In particular, $s^*W$ is the functor $z\mapsto\operatorname{Path}_Z(z,p_U)$, with transport by concatenation.
The $q_x$ are active in $\Mol_n^+$ (\lk{section*.776}{Proposition\nobreakspace 7.3.15\null \nobreakspace\textup{{\textup  {(iii)}}\null }}), so \lk{lemma.8.1.6}{Lemma\nobreakspace 8.1.6\null } with target $U$ gives a natural equivalence $\pi^*s^*W\simeq W|_{\cK}$.
On categories of elements, with the definition of $\cC_0$ in \lk{construction.8.8.14}{Construction\nobreakspace 8.8.14\null }, this gives
\[
  \cC_0=\cC\mathop{\times}_{\cF}\cK\simeq\cK\mathop{\times}_Z\{p_U\}\simeq J
  \qquad\text{over }\cK\simeq J\times Z,
\]
with terminal object $(c_n,p_U)$ and the constant path.

\emph{Step~3: transport and assertion~\lk{section*.1096}{\textup{{\textup  {(iii)}}\null }}.}
We show that $W$ inverts every arrow $u\colon(\theta',gu)\to(\theta,g)$ of $\cF$.
Factor $u$ in $\Theta_n$ as an active map followed by an inert map (\lk{lemma.5.3.11}{Lemma\nobreakspace 5.3.11\null }); the intermediate object lies in $\cF$ by Step~1.
Active maps act by equivalences (\lk{lemma.8.1.6}{Lemma\nobreakspace 8.1.6\null }).
For inert $u$, \lk{section*.1089}{Lemma\nobreakspace 8.8.16\null \nobreakspace\textup{{\textup  {(i)}}\null }} and Step~1 reduce us to $\theta=\psi\circ_i\theta'$ or $\theta=\theta'\circ_i\psi$.
Let $\alpha\colon D\inertto\psi$, $h$ and $r$ be as in \lk{section*.1091}{Lemma\nobreakspace 8.8.16\null \nobreakspace\textup{{\textup  {(iii)}}\null }}.
The marks of $g$ and $gu$ lie in $Z$, so \lk{lemma.8.8.15}{Lemma\nobreakspace 8.8.15\null } factors $g|_\psi$ through $(\rho_nU)_{\leq i}$.
Restriction along $\alpha$ is an equivalence on maps into $(\rho_nU)_{\leq i}$ by \lk{section*.1090}{Lemma\nobreakspace 8.8.16\null \nobreakspace\textup{{\textup  {(ii)}}\null }}, so $g|_\psi\simeq(g|_D)h$ relative to $D$, and $g\simeq(gu)r$ relative to $\theta'$.
With this path, $r$ is an arrow $(\theta,g)\to(\theta',gu)$ of $\cF$ with $ru=\id$, so $u^*r^*\simeq\id$ on $W$.
Since $r^*$ is an equivalence by \lk{lemma.8.1.6}{Lemma\nobreakspace 8.1.6\null }, $u^*$ is its inverse.

Over $\Fun([1],\cF)$, the arrows of $\cC$ are classified by $\operatorname{ev}_1^*W$, and source evaluation is transport $\operatorname{ev}_1^*W\to\operatorname{ev}_0^*W$, which is an equivalence.
Since $\cC_1$ is the inverse image of $\cF_{Z_U}^{\mathrm{dec}}$, restriction to the arrows of \lk{construction.8.8.14}{Construction\nobreakspace 8.8.14\null } gives
\[
  B'\simeq B'_{Z_U}\mathop{\times}_{\cK}\cC_0\simeq B'_{Z_U}\mathop{\times}_{Z,\,p_U}\ast,
\]
where the map to $Z$ is $\pi\operatorname{ev}_0$.
By \lk{section*.921}{Lemma\nobreakspace 8.4.5\null \nobreakspace\textup{{\textup  {(i)}}\null }}, this pullback over the space $Z$ remains a pullback after groupoid completion, and the map $\abs{B'_{Z_U}}\to Z$ is $q_{Z_U}$.
This proves~\lk{section*.1096}{\textup{{\textup  {(iii)}}\null }}.

\emph{Step~4: the two Segalifications.}
Let $X^-\subseteq X$ be the non-active subpresheaf, so that $X^-=X\times_NN^{\mathrm{miss}}$ by Step~2.
We show that the maps $\Lseg_{\Theta_n}N^{\mathrm{miss}}\to N$ and $\Lseg_{\Theta_n}X^-\to N$ are equivalences.
The first is \lk{section*.1086}{Lemma\nobreakspace 8.8.13\null \nobreakspace\textup{{\textup  {(ii)}}\null }}.
For the second, let $I_U$ be the category of proper inert occurrences $V\inertto U$.
The map $\colim_{V\in I_U}(\yo V)|_{\Theta_n}\to X^-$ is an equivalence.
Indeed, at $\theta$ its fibre over $f$ is the groupoid completion of the category of factorizations of $f$ through objects of $I_U$.
This category has the active--inert factorization of $f$ as initial object (\lk{theorem.7.1.41}{Theorem\nobreakspace 7.1.41\null }): its inert factor is proper because $f$ is non-active, and the comparison maps are inert by right cancellation.
Each $V\in I_U$ has $\vec c(V)<_{\mathrm{lex}}\vec c(U)$ (\lk{section*.1082}{Lemma\nobreakspace 8.8.11\null \nobreakspace\textup{{\textup  {(i)}}\null }}), so \lk{section*.1077}{Hypothesis\nobreakspace 8.8.6\null \nobreakspace\textup{{\textup  {(2)}}\null }} identifies the Segalified diagram with $V\mapsto\operatorname{N}_V$.
Moreover, $\colim_{I_U}\Gen(V)\simeq\Gen(U)$.
Indeed, by \lk{theorem.3.3.12}{Theorem\nobreakspace 3.3.12\null } and \lk{section*.736}{Proposition\nobreakspace 7.2.38\null \nobreakspace\textup{{\textup  {(i)}}\null }}, evaluation at an atom $P$ computes the colimit of the spaces of inert maps $P\inertto V$.
Every inert $P\inertto U$ is proper, since $U$ is composite and $P$ is an identity-extended atom (\lk{convention.7.2.37}{Convention\nobreakspace 7.2.37\null }), and the category of its factorizations through $I_U$ has the factorization through itself as initial object.
Applying \lk{section*.523}{Theorem\nobreakspace 5.3.28\null \nobreakspace\textup{{\textup  {(iv)}}\null }} proves the second equivalence.

\emph{Step~5: local attachments.}
Consider either of the triples
\[
  (R,A,H)=(N^{\leq Z_U},N^{\mathrm{miss}},\cF)
  \qquad\text{or}\qquad
  (R,A,H)=(X,X^-,\cC),
\]
where $H$ is the full subcategory of the category of elements of $R$ on the elements outside $A$.
For $x\in H$ with image $(\theta,g)$ in $\cF$, put
\[
  Y_x=y_{\Theta_n}(\theta),
  \qquad
  T_x=Y_x\mathop{\times}_RA=Y_x\mathop{\times}_NN^{\mathrm{miss}},
  \qquad
  L_x=\Lseg_{\Theta_n}T_x,
\]
the second identification by Step~2.
There is a pushout of presheaves
\[
  R\simeq A\mathop{\amalg}_{\colim_HT_x}\colim_HY_x.
\]
Indeed, evaluate at $\eta$ and take fibres over $a\in R(\eta)$.
If $a\in A(\eta)$, the fibres of the two colimit terms agree.
Otherwise the fibres of $A$ and of $T_x$ are empty, and the fibre of $\colim_HY_x$ is the groupoid completion of the category of arrows from $(\eta,a)$ into $H$, which has the identity as initial object.

To compute $L_x$, let $S(e)\subseteq E$, for an elementary globe $e\colon c_j\inertto\theta$ with $0\leq j\leq n$, be the set of coordinates of \lk{construction.8.8.5}{Construction\nobreakspace 8.8.5\null } that take the value $0_j$ of \lk{section*.214}{Lemma\nobreakspace 2.6.15\null \nobreakspace\textup{{\textup  {(ii)}}\null }} on $g(e)$.
For $\varnothing\neq S\subseteq E$, let $T_{x,S}\subseteq Y_x$ be the zero fibre of the $S$-coordinates of the grading induced by $g$.
As in the proof of \lk{lemma.8.8.13}{Lemma\nobreakspace 8.8.13\null }, a map $v\colon\eta\to\theta$ lies in $T_{x,S}$ if and only if the coordinates in $S$ vanish on $gv(p_\eta)$, and the colimit computation there gives $T_x\simeq\colim_{\varnothing\neq S}T_{x,S}$, with subsets ordered by reverse inclusion.
The nerve preserves pullbacks (\lk{proposition.A.3.17}{Proposition\nobreakspace A.3.17\null }), so \lk{lemma.2.6.13}{Lemma\nobreakspace 2.6.13\null } applied to the inert zero point identifies $T_{x,S}$ with the nerve of the free category on the subcomputad of $\theta$ on the elementary globes $e$ with $S\subseteq S(e)$.
Here the generators of a globular sum are its elementary globes (\lk{section*.277}{Theorem\nobreakspace 3.2.3\null \nobreakspace\textup{{\textup  {(iii)}}\null }}, \lk{lemma.4.1.5}{Lemma\nobreakspace 4.1.5\null }).
For each generator, the subsets $S$ with $S\subseteq S(e)$ form an empty poset or one with initial object $S(e)$.
Hence the colimit of these subcomputads has exactly the generators with $S(e)\neq\varnothing$ (\lk{lemma.2.1.7}{Lemma\nobreakspace 2.1.7\null }, \lk{lemma.2.6.1}{Lemma\nobreakspace 2.6.1\null }), and $L_x$ is the nerve of the free category on it (\lk{section*.523}{Theorem\nobreakspace 5.3.28\null \nobreakspace\textup{{\textup  {(iv)}}\null }}).

For an elementary globe of dimension $j<n$, every coordinate of dimension $n$ vanishes, and there is at least one.
For an elementary $n$-globe $e$, the restriction lies in the sieve $\cF_U^{\leq Z_U}$, so $S(e)=\varnothing$ if and only if $g(e)\in Z$.
Hence $L_x\to Y_x$ is an equivalence if the image of $x$ lies in $\cF_{Z_U}^{\mathrm{dec}}$.
If it lies in $\cK$, only $e^*$ is deleted, with its whole boundary, and reattaching it gives a pushout $L_x\amalg_{\partial c_n}yc_n\simeq Y_x$ along $e^*$ (\lk{lemma.2.1.9}{Lemma\nobreakspace 2.1.9\null }, \lk{section*.523}{Theorem\nobreakspace 5.3.28\null \nobreakspace\textup{{\textup  {(iv)}}\null }}).
At $s(z)$ the deletion is the inclusion $\partial c_n\to yc_n$.
The maps $q_x\colon x\to s\pi x$ give a square from $L_x\to Y_x$ to $\partial c_n\to yc_n$ over $N$.
It is a pushout, because pushing the attachment along $L_x\to\partial c_n$ reattaches $yc_n$ along $\id_{\partial c_n}$, as $q_xe^*=\id_{c_n}$.

\emph{Step~6: assertion~\lk{section*.1095}{\textup{{\textup  {(ii)}}\null }}.}
Let $\cE=\Seg(\Theta_n)_{/N}$ and $\cD=\cE_{N/}$, whose zero object is $N$ with its identity section.
Put $V(x)=N\amalg_{L_x}Y_x$ in $\cD$, using $L_x\to\Lseg_{\Theta_n}A\simeq N$ (Step~4).
Segalifying the pushout of Step~5 gives
\[
  \Lseg_{\Theta_n}R\simeq N\mathop{\amalg}_{\colim_HL_x}\colim_HY_x\simeq\colim_H^{\cD}V,
\]
because maps under $N$ out of the middle term are compatible maps out of the $Y_x$ whose restrictions to the $L_x$ are fixed by the section.

For $H=\cF$ put $(I,D,B)=(\cK,\cF_{Z_U}^{\mathrm{dec}},B'_{Z_U})$, and for $H=\cC$ put $(I,D,B)=(\cC_0,\cC_1,B')$.
In both cases $I$ is closed under sources and $D$ is its complement (Steps~1 and~2), and $V$ vanishes on $D$ by Step~5.
By \lk{lemma.8.8.17}{Lemma\nobreakspace 8.8.17\null },
\[
  \colim_H^{\cD}V\simeq\Bigl(\colim_I^{\cD}V\Bigr)\mathop{\amalg}_{\colim_B^{\cD}\operatorname{ev}_0^*V}N.
\]
Let $Q=Z$ in the first case and $Q=\ast$ in the second, mapped to $Z$ by the identity and by $p_U$.
By Steps~1 and~2, $I\simeq J\times Q$ over $\cK$, so $\abs{I}\simeq Q$ because $J$ has a terminal object.
Write $b\colon\abs{B}\to Q$ for the source projection after groupoid completion.
On $I$, the collapse pushouts of Step~5 identify $V$ with the family $z\mapsto N\amalg_{\partial c_n}yc_n$ pulled back from $Q$, with $yc_n\to N$ classified by the image of $z$ in $Z$.
Thus the colimits over $I$ and over $B$ are
\[
  N\mathop{\amalg}_{\partial c_n\times Q}(yc_n\times Q)
  \qquad\text{and}\qquad
  N\mathop{\amalg}_{\partial c_n\times\abs{B}}(yc_n\times\abs{B}),
\]
with the map between them induced by $b$.
Indeed, after forgetting the maps to $N$ the objects $yc_n$ and $\partial c_n$ are constant, their colimits are products computed pointwise, since a product with a constant space is Segal, and the maps to $N$ descend along groupoid completion because the parameter lies in a space.
Pasting with the map to the zero object $N$ gives
\[
  \Lseg_{\Theta_n}R\simeq N\mathop{\amalg}_P(yc_n\times Q),
  \qquad
  P=(\partial c_n\times Q)\mathop{\amalg}_{\partial c_n\times\abs{B}}(yc_n\times\abs{B}),
\]
because a map under $N$ out of either side prescribes the boundary over $Q$ and the globe over $\abs{B}$, compatibly on the boundary over $\abs{B}$; this includes the case $B=\varnothing$.
For $R=N^{\leq Z_U}$, $b=q_{Z_U}$ and the section is $\sigma$ (\lk{construction.8.8.14}{Construction\nobreakspace 8.8.14\null }).
For $R=X$, the mark path over $\cC_0$ identifies the attaching family with the constant $p_U$, so $P=P_0$.
These are the two pushouts of~\lk{section*.1095}{\textup{{\textup  {(ii)}}\null }}.
\end{proof}

\begin{proposition}[The section $\operatorname{N}_U\to M_{Z_U}$ is an equivalence]
\label{prop:actnec-multigraded-segalification}
Let $n\geq2$ and let $U\in\Mol_n$ be composite of intrinsic dimension $n$, with $M_{Z_U}$, $\sigma$, and $r$ as in \lk{construction.8.8.14}{Construction\nobreakspace 8.8.14\null }.
Then:
\begin{enumerate}[label=\textup{(\roman*)}]
  \item\ilb{item:actnec-multigraded-segalification-retraction}
  The retraction $r\colon M_{Z_U}\to\operatorname{N}_U$ restricts to an equivalence $M_{Z_U}^{\leq Z_U}=M_{Z_U}\times_{\operatorname{N}_U}\operatorname{N}_U^{\leq Z_U}\xrightarrow{\simeq}\operatorname{N}_U^{\leq Z_U}$ in $\PSh(\Theta_n)$.
  \item\ilb{item:actnec-multigraded-segalification-section}
  Consequently, the section $\sigma\colon\operatorname{N}_U\to M_{Z_U}$ is an equivalence in $\Seg(\Theta_n)$.
\end{enumerate}
\end{proposition}
\begin{proof}[prf:actnec-multigraded-segalification]
\emph{Assertion~\lk{section*.1098}{\textup{{\textup  {(i)}}\null }}.}
Set $Y_0=\delta_n^*\operatorname{N}_U^{\leq Z_U}$ and $Y_k=\Lseg_k(Y_{k-1})$ ($1\leq k\leq n$) over $\delta_n^*\operatorname{N}_U$.
Each $Y_k$ is reduced by \cite[{Lemma~2.15(1)}]{BS25}.
We verify inductively on $k=0,\ldots,n$ that $Y_k^{\leq Z_U}=Y_k\times_{\delta_n^*\operatorname{N}_U}\delta_n^*\operatorname{N}_U^{\leq Z_U}\xrightarrow{\simeq}\delta_n^*\operatorname{N}_U^{\leq Z_U}$ (immediate at $k=0$).
In the step $k-1\to k$, fix all coordinates except the $k$-th and write $A_\bullet\to B_\bullet$ with $B_\bullet\in\Seg(\Delta)$ and $B_\bullet^{\leq Z_U}\subseteq B_\bullet$ a union of components in each degree.
If an earlier coordinate is $0$, the row is constant and $\Lseg_k$ is the identity; at degree $t=0$, $\Lseg_k(A_\bullet)_0\simeq A_0$.
For $t\geq1$, universality of colimits in $\Spa$ \cite[{Corollary~7.7.3.23, \href{https://kerodon.net/tag/05V5}{Tag\nobreakspace 05V5}}]{Lur18} and the necklace formula (\lk{proposition.2.2.4}{Proposition\nobreakspace 2.2.4\null }) give
\[
  \bigl(\Lseg_k(A_\bullet)_t\bigr)^{\leq Z_U}\simeq\colim_{(N_1,\ldots,N_t)\in(\Nec^{\op})^t}\bigl(\Map(N_1\vee\cdots\vee N_t,A_\bullet)\mathop{\times}_{B_t}B_t^{\leq Z_U}\bigr).
\]
For $N=N_1\vee\cdots\vee N_t=\Delta^{r_1}\vee\cdots\vee\Delta^{r_s}$ of total length $R=\sum r_j$, the map $\Map(N,B_\bullet)\simeq B_R\to B_t$ comes from an active map $[t]\actto[R]$ in $\Delta$, which maps under $\delta_n$ to an active map in $\Theta_n$; because membership in $\cF_U^{\leq Z_U}$ depends only on the mark, $B_R\times_{B_t}B_t^{\leq Z_U}=B_R^{\leq Z_U}$.
Since $\cF_U^{\leq Z_U}$ is a sieve (\lk{section*.1085}{Lemma\nobreakspace 8.8.13\null \nobreakspace\textup{{\textup  {(i)}}\null }}), the Segal equivalence $B_R\simeq B_{r_1}\times_{B_0}\cdots\times_{B_0}B_{r_s}$ carries $B_R^{\leq Z_U}$ into $B_{r_1}^{\leq Z_U}\times_{B_0^{\leq Z_U}}\cdots\times_{B_0^{\leq Z_U}}B_{r_s}^{\leq Z_U}$.
By induction $A_r^{\leq Z_U}\xrightarrow{\simeq}B_r^{\leq Z_U}$, so $\Map(N,A_\bullet)\times_{B_t}B_t^{\leq Z_U}\xrightarrow{\simeq}\Map(N,B_\bullet)\times_{B_t}B_t^{\leq Z_U}$; taking colimits over $(\Nec^{\op})^t$ gives $(\Lseg_k(A_\bullet)_t)^{\leq Z_U}\xrightarrow{\simeq}B_t^{\leq Z_U}$.

At $k=n$, \lk{lemma.8.8.1}{Lemma\nobreakspace 8.8.1\null } gives $M_{Z_U}(c_j)^{\leq Z_U}\xrightarrow{\simeq}\operatorname{N}_U(c_j)^{\leq Z_U}$ for every globe $c_j=\delta_n(1^j,0^{n-j})$.
For every $\theta\in\Theta_n$, we have $M_{Z_U}(\theta)\simeq\lim_{\mathsf{El}(\theta)^{\op}}M_{Z_U}(c_j)$ and $\operatorname{N}_U(\theta)\simeq\lim_{\mathsf{El}(\theta)^{\op}}\operatorname{N}_U(c_j)$.
The sieve condition (\lk{section*.1085}{Lemma\nobreakspace 8.8.13\null \nobreakspace\textup{{\textup  {(i)}}\null }}) gives a map
\[
  \operatorname{N}_U(\theta)^{\leq Z_U}
  \longrightarrow
  \lim_{\mathsf{El}(\theta)^{\op}}\operatorname{N}_U(c_j)^{\leq Z_U}.
\]
Pull back $\lim_{\mathsf{El}(\theta)^{\op}} M_{Z_U}(c_j)^{\leq Z_U}\to\lim_{\mathsf{El}(\theta)^{\op}}\operatorname{N}_U(c_j)^{\leq Z_U}$ along this map.
By the Segal equivalences and commutation of limits with pullbacks, the resulting map is $M_{Z_U}(\theta)^{\leq Z_U}\to\operatorname{N}_U(\theta)^{\leq Z_U}$.
It is an equivalence by the globe comparisons.

\emph{Assertion~\lk{section*.1099}{\textup{{\textup  {(ii)}}\null }}.}
Both the localization unit $\eta\colon\operatorname{N}_U^{\leq Z_U}\to M_{Z_U}$ and $\sigma\circ r\circ\eta\colon\operatorname{N}_U^{\leq Z_U}\to M_{Z_U}$ compose with $r$ to $\operatorname{N}_U^{\leq Z_U}\to\operatorname{N}_U$, hence factor as sections of the equivalence $r^{\leq Z_U}$ of~\lk{section*.1098}{\textup{{\textup  {(i)}}\null }}.
Thus $\sigma\circ r\circ\eta\simeq\eta$, forcing $\sigma\circ r\simeq\id_{M_{Z_U}}$ by the universal property of $M_{Z_U}=\Lseg_{\Theta_n}(\operatorname{N}_U^{\leq Z_U})$.
Since $r\circ\sigma\simeq\id_{\operatorname{N}_U}$, $\sigma$ is an equivalence.
\end{proof}

\begin{construction}[Bundles coinduced from a point]
\label{con:actnec-pointed-coinduced-bundle}
Let $n\geq2$, let $U\in\Mol_n$ be composite of intrinsic dimension $n$ (\lk{definition.8.8.4}{Definition\nobreakspace 8.8.4\null }), and let $(E,x_0)\in\Spa_*=\Spa_{\ast/}$ be a small pointed space.
Write $p\colon\ast\to Z_U^{\op}$ for the point $p_U\in Z_U$, and let $\operatorname{Coind}_{Z_U}(E)\to Z_U$ with section $0_{Z_U}\colon Z_U\to\operatorname{Coind}_{Z_U}(E)$ be the unstraightening of the right Kan extension $p_*^{\Spa}(E)\colon Z_U^{\op}\to\Spa$ equipped with $0_{Z_U}=p_*^{\Spa}(x_0)$.

In $\Spa_*$, form $\mathcal F_E=p_*(E,x_0)\colon Z_U^{\op}\to\Spa_*$ and consider the chain of sieves (\lk{section*.1085}{Lemma\nobreakspace 8.8.13\null \nobreakspace\textup{{\textup  {(i)}}\null }}, \lk{section*.1094}{Proposition\nobreakspace 8.8.18\null \nobreakspace\textup{{\textup  {(i)}}\null }})
\[
  \cF_U^{\mathrm{miss}}
  \longmono\cF_U^{\mathrm{miss}}\cup\cK_{Z_U}
  \longmono\cF_U^{\leq Z_U}
  \xhookrightarrow{\ \iota\ }(\Theta_n)_{/\operatorname{N}_U}.
\]
Let $M_0\colon(\cF_U^{\leq Z_U})^{\op}\to\Spa_*$ be obtained from $\mathcal F_E\circ\pi_{Z_U}^{\op}\colon\cK_{Z_U}^{\op}\to\Spa_*$ by right Kan extension along $j_1\colon\cK_{Z_U}^{\op}\hookrightarrow(\cF_U^{\mathrm{miss}}\cup\cK_{Z_U})^{\op}$ followed by left Kan extension along $j_2\colon(\cF_U^{\mathrm{miss}}\cup\cK_{Z_U})^{\op}\hookrightarrow(\cF_U^{\leq Z_U})^{\op}$.
Let $\iota_*M_0\colon(\Theta_n)_{/\operatorname{N}_U}^{\op}\to\Spa_*$ be its right Kan extension along $\iota^{\op}$.
Applying the forgetful functor $U_{\Spa_*}\colon\Spa_*\to\Spa$ and unstraightening $U_{\Spa_*}\circ\iota_*M_0\colon(\Theta_n)_{/\operatorname{N}_U}^{\op}\to\Spa$ \cite[{Theorem~2.2.1.2 and Proposition~2.2.1.1}]{Lur09} defines $H_{(E,x_0)}\in\PSh(\Theta_n)_{/\operatorname{N}_U}$ equipped with the zero section $0\colon\operatorname{N}_U\to H_{(E,x_0)}$ induced by $\const_\ast\to\iota_*M_0$.
\end{construction}

\begin{proposition}[Coinduced pointed-space bundles over $\operatorname{N}_U$]
\label{prop:actnec-pointed-weil}
Let $n\geq2$, let $U\in\Mol_n$ be composite of intrinsic dimension $n$, let $(E,x_0)\in\Spa_*$ be a small pointed space, and let $\operatorname{Coind}_{Z_U}(E)\to Z_U$ and $H_{(E,x_0)}\in\PSh(\Theta_n)_{/\operatorname{N}_U}$ be as in \lk{construction.8.8.20}{Construction\nobreakspace 8.8.20\null }.
Then:
\begin{enumerate}[label=\textup{(\roman*)}]
  \item\ilb{item:actnec-pointed-weil-mapping}
  For every map of spaces $q\colon X\to Z_U$, there is a natural equivalence
  \[
    \Map_{\Spa_{/Z_U}}\bigl(X,\operatorname{Coind}_{Z_U}(E)\bigr)\simeq\Map_{\Spa}\bigl(\fib_{p_U}(q),E\bigr),
  \]
  intertwining precomposition $q^*\colon\Map_{\Spa_{/Z_U}}(Z_U,\operatorname{Coind}_{Z_U}(E))\to\Map_{\Spa_{/Z_U}}(X,\operatorname{Coind}_{Z_U}(E))$ with the constant-map functor $\const\colon E\to\Map_{\Spa}(\fib_{p_U}(q),E)$ and sending $0_{Z_U}\circ q$ to $\const_{x_0}$.
  \item\ilb{item:actnec-pointed-weil-object}
  The presheaf $H_{(E,x_0)}$ belongs to $\Seg(\Theta_n)_{/\operatorname{N}_U}$, and for every $\theta\in\Theta_n$ and $g\in\operatorname{N}_U(\theta)$, the homotopy fibre of $H_{(E,x_0)}(\theta)\to\operatorname{N}_U(\theta)$ over $g$ is naturally equivalent to
  \[
    \prod_{\substack{e\in\operatorname{El}_n(\theta)\\ g(e)\in Z_U}}\operatorname{Coind}_{Z_U}(E)_{g(e)}.
  \]
  In particular, $H_{(E,x_0)}(\partial c_n)\xrightarrow{\simeq}\operatorname{N}_U(\partial c_n)$ and $H_{(E,x_0)}(c_n)\times_{\operatorname{N}_U(c_n)}Z_U\simeq\operatorname{Coind}_{Z_U}(E)$ over $Z_U$, carrying $0|_{Z_U}$ to $0_{Z_U}$.
\end{enumerate}
\end{proposition}
\begin{proof}[prf:actnec-pointed-weil]
\emph{Assertion~\lk{section*.1101}{\textup{{\textup  {(i)}}\null }}.}
Since $\Spa$ has small limits, restriction $p^*\colon\Fun(Z_U^{\op},\Spa)\to\Spa$ admits right Kan extension $p_*^{\Spa}$ as right adjoint (\cite[{Proposition~7.3.5.1, \href{https://kerodon.net/tag/0300}{Tag\nobreakspace 0300}}]{Lur18}, \cite[{dual of Corollary~7.3.6.3, \href{https://kerodon.net/tag/030B}{Tag\nobreakspace 030B}}]{Lur18}).
Under straightening $\Spa_{/Z_U}\simeq\Fun(Z_U^{\op},\Spa)$ \cite[{Theorem~2.2.1.2 and Proposition~2.2.1.1}]{Lur09}, a map $q\colon X\to Z_U$ corresponds to $F_q\colon Z_U^{\op}\to\Spa$ with $p^*F_q\simeq\fib_{p_U}(q)$ naturally in $(X,q)\in\Spa_{/Z_U}$ (and $F_{\id_{Z_U}}\simeq\const_\ast$ with $p^*F_{\id_{Z_U}}\simeq\ast$).
The adjunction $p^*\dashv p_*^{\Spa}$ therefore gives
\[
  \Map_{\Spa_{/Z_U}}\bigl(X,\operatorname{Coind}_{Z_U}(E)\bigr)
  \simeq\Map_{\Fun(Z_U^{\op},\Spa)}\bigl(F_q,p_*^{\Spa}(E)\bigr)
  \simeq\Map_{\Spa}\bigl(\fib_{p_U}(q),E\bigr),
\]
intertwining $q\colon(X,q)\to(Z_U,\id_{Z_U})$ with $\fib_{p_U}(q)\to\ast$ (hence $q^*$ with $\const\colon E\to\Map_{\Spa}(\fib_{p_U}(q),E)$) and, by naturality in $x_0\colon\ast\to E$, carrying $0_{Z_U}\circ q=p_*^{\Spa}(x_0)\circ(F_q\to\const_\ast)$ to $\const_{x_0}$.

\emph{Assertion~\lk{section*.1102}{\textup{{\textup  {(ii)}}\null }}.}
\emph{Step~1: On $(\cF_U^{\leq Z_U})^{\op}$, the pointed diagram $M_0$ is trivial off $\cK_{Z_U}$.}
The undercategory $\Spa_*=\Spa_{\ast/}$ is presentable \cite[{Proposition~9.5.4.1, \href{https://kerodon.net/tag/06P6}{Tag\nobreakspace 06P6}}]{Lur18}, hence complete and cocomplete \cite[{Theorem~9.5.1.1, \href{https://kerodon.net/tag/06PU}{Tag\nobreakspace 06PU}}]{Lur18}, with zero object $\ast=(\id_\ast\colon\ast\to\ast)$.
The forgetful functor $U_{\Spa_*}\colon\Spa_*\to\Spa$ admits left adjoint $(-)_+=(-)\amalg\ast$, hence preserves small limits \cite[{Corollary~7.1.4.28, \href{https://kerodon.net/tag/02KE}{Tag\nobreakspace 02KE}}]{Lur18}.
Right Kan extension $p_*\colon\Spa_*\to\Fun(Z_U^{\op},\Spa_*)$ along $p\colon\ast\to Z_U^{\op}$ satisfies $U_{\Spa_*}\circ p_*\simeq p_*^{\Spa}\circ U_{\Spa_*}$ (passing to right adjoints from $(-)_+\circ p^*\simeq p^*\circ(-)_+$), sending the unique pointed map $\ast\to(E,x_0)$ to $0_{Z_U}=p_*^{\Spa}(x_0)$.

In \lk{construction.8.8.20}{Construction\nobreakspace 8.8.20\null }, right Kan extension along $j_1$ evaluates on each $m\in\cF_U^{\mathrm{miss}}$ as the empty limit $\ast$, since $\cF_U^{\mathrm{miss}}$ is a sieve and hence $m/j_1=\varnothing$.
Left Kan extension along $j_2$ evaluates on each $d\in\cF_{Z_U}^{\mathrm{dec}}$ as the empty colimit $\ast$, since $\cF_U^{\mathrm{miss}}\cup\cK_{Z_U}$ is a sieve in $\cF_U^{\leq Z_U}$ and hence $j_2/d=\varnothing$.
Thus $M_0\colon(\cF_U^{\leq Z_U})^{\op}\to\Spa_*$ has value $\mathcal F_E(\pi_{Z_U}(x))$ on $x\in\cK_{Z_U}$ and $\ast$ elsewhere (\cite[{Corollary~7.3.5.8, \href{https://kerodon.net/tag/0307}{Tag\nobreakspace 0307}}]{Lur18}, \cite[{Corollary~7.3.6.15 and its dual, \href{https://kerodon.net/tag/030S}{Tag\nobreakspace 030S}}]{Lur18}).

\emph{Step~2: The right Kan extension is a product over marked elementary globes.}
Fix $(\theta,g)\in(\Theta_n)_{/\operatorname{N}_U}$.
Active--inert factorization (\lk{section*.88}{Proposition\nobreakspace 1.2.15\null \nobreakspace\textup{{\textup  {(vi)}}\null }}, \lk{lemma.5.3.11}{Lemma\nobreakspace 5.3.11\null }, \lk{lemma.5.3.15}{Lemma\nobreakspace 5.3.15\null }) equips the inclusion of the finite poset $\cP$ of inert subobjects $\psi\inertto\theta$ with $(\psi,g|_\psi)\in\cF_U^{\leq Z_U}$ into $(\cF_U^{\leq Z_U})_{/(\theta,g)}$ with a left adjoint (membership in $\cF_U^{\leq Z_U}$ depends only on the mark), so $\cP^{\op}$ is initial in $((\cF_U^{\leq Z_U})_{/(\theta,g)})^{\op}$ (\lk{section*.3053}{Proposition\nobreakspace A.1.3\null \nobreakspace\textup{{\textup  {(ii)}}\null }}) and $(\iota_*M_0)(\theta,g)\simeq\lim_{\psi\in\cP^{\op}}M_0(\psi,g|_\psi)$ in $\Spa_*$.
For each $e\in\operatorname{El}_n(\theta)$ with $g(e)\in Z_U$, the cosieve $\cP_e=\{\psi\in\cP:e\inertto\psi\}$ lies in $\cK_{Z_U}$ with minimum element $e$; these cosieves are pairwise disjoint by uniqueness of $e^*$ (\lk{section*.1094}{Proposition\nobreakspace 8.8.18\null \nobreakspace\textup{{\textup  {(i)}}\null }}), and $M_0$ takes the terminal value $\ast$ outside $\coprod_e\cP_e$.
In $\cP^{\op}$, $\cU=\coprod_e\cP_e^{\op}$ is a sieve outside which $M_0\simeq\ast$, so $M_0|_{\cP^{\op}}$ is the right Kan extension of $M_0|_{\cU}$ along $i_{\cU}\colon\cU\hookrightarrow\cP^{\op}$ (dual of \cite[{Corollary~7.3.6.15, \href{https://kerodon.net/tag/030S}{Tag\nobreakspace 030S}}]{Lur18}), giving $\lim_{\cP^{\op}}M_0\simeq\lim_{\cU}M_0\simeq\prod_e\lim_{\cP_e^{\op}}M_0$ (dual of \cite[{Corollary~7.3.6.3, \href{https://kerodon.net/tag/030B}{Tag\nobreakspace 030B}}]{Lur18}).
On each $\cP_e$, the unique transformation $\const_e\Rightarrow\id_{\cP_e}$ maps under $\pi_{Z_U}$ to an equivalence $\const_{g(e)}\simeq\pi_{Z_U}|_{\cP_e}$ in the space $Z_U$, and $\abs{\cP_e^{\op}}\simeq\ast$ since $e$ is terminal in $\cP_e^{\op}$, so $\lim_{\cP_e^{\op}}M_0\simeq\mathcal F_E(g(e))$ and
\[
  (\iota_*M_0)(\theta,g)\simeq\prod_{\substack{e\in\operatorname{El}_n(\theta)\\ g(e)\in Z_U}}\mathcal F_E(g(e))
  \qquad\text{in }\Spa_*.
\]
\emph{Step~3: The product gives the Segal comparison and globe values.}
Applying the limit-preserving functor $U_{\Spa_*}$ yields the asserted fibre formula for $H_{(E,x_0)}$.
Comparing fibres of $H_{(E,x_0)}(\theta)\to\lim_{c\in\mathsf{El}(\theta)^{\op}}H_{(E,x_0)}(c)$ over $\operatorname{N}_U(\theta)\simeq\lim_{c\in\mathsf{El}(\theta)^{\op}}\operatorname{N}_U(c)$ shows that $H_{(E,x_0)}\in\Seg(\Theta_n)_{/\operatorname{N}_U}$.
The product is empty at the globes $c_j$ with $j<n$.
By \lk{section*.58}{Lemma\nobreakspace 1.1.27\null \nobreakspace\textup{{\textup  {(ii)}}\null }}, the successive boundary pushouts building $\partial c_n$ are computed pointwise on grids, with reduced Segal values, so they are pushouts in $\Seg(\Theta_n)$ (\lk{proposition.5.3.7}{Proposition\nobreakspace 5.3.7\null }).
Evaluation on $\partial c_n$ is therefore a limit of evaluations on the globes $c_j$ with $j<n$, and $H_{(E,x_0)}(\partial c_n)\xrightarrow{\simeq}\operatorname{N}_U(\partial c_n)$.
Base change along $\{c_n\}\times Z_U\hookrightarrow\cK_{Z_U}\hookrightarrow(\Theta_n)_{/\operatorname{N}_U}$ yields $H_{(E,x_0)}(c_n)\times_{\operatorname{N}_U(c_n)}Z_U\simeq\operatorname{Coind}_{Z_U}(E)$ carrying $0|_{Z_U}$ to $0_{Z_U}$.
\end{proof}

\begin{proposition}[The $\Theta_n$-nerve of a molecule is the Segalification of its restriction]
\label{prop:actnec-space-valued-right-kan}
Let $n\geq0$.
For every $U\in\Mol_n^+$, the canonical map
\[
  \Lseg_{\Theta_n}\bigl((\yo U)|_{\Theta_n}\bigr)\xrightarrow{\ \simeq\ }\operatorname{N}_U
\]
is an equivalence in $\Seg(\Theta_n)$.
\end{proposition}
\begin{proof}[prf:actnec-space-valued-right-kan]
We induct on $n\geq0$ and, for fixed $n$, lexicographically on $\vec c(U)\in\N^n$.
For $n\leq1$, realization identifies $\Mol_n^+$ with $\Theta_n$ (\lk{convention.7.1.47}{Convention\nobreakspace 7.1.47\null }, \lk{corollary.7.3.17}{Corollary\nobreakspace 7.3.17\null }), so $(\yo U)|_{\Theta_n}\simeq\operatorname{N}_U$ is already Segal.
Assume $n\geq2$ and \lk{hypothesis.8.8.6}{Hypothesis\nobreakspace 8.8.6\null }.
If $\Gen_n(U)=\varnothing$, then $U\simeq J_{n-1}^nU'$ for some $U'\in\Mol_{n-1}^+$ (\lk{proposition.3.2.5}{Proposition\nobreakspace 3.2.5\null }, \lk{section*.877}{Proposition\nobreakspace 8.2.36\null \nobreakspace\textup{{\textup  {(i)}}\null }}), and \lk{lemma.8.8.8}{Lemma\nobreakspace 8.8.8\null } proves the claim.
If $U$ is an $n$-atom, then \lk{lemma.8.8.9}{Lemma\nobreakspace 8.8.9\null } proves the claim.

Assume now that $U$ is composite of intrinsic dimension $n$, so \lk{proposition.8.8.18}{Proposition\nobreakspace 8.8.18\null }, \lk{proposition.8.8.19}{Proposition\nobreakspace 8.8.19\null }, and \lk{proposition.8.8.21}{Proposition\nobreakspace 8.8.21\null } apply, and put $K=\abs{B'}$.
For every small pointed space $(E,x_0)\in\Spa_*$, map the equivalence $\sigma\colon\operatorname{N}_U\xrightarrow{\simeq}M_{Z_U}$ (\lk{section*.1099}{Proposition\nobreakspace 8.8.19\null \nobreakspace\textup{{\textup  {(ii)}}\null }}) into $H_{(E,x_0)}\in\Seg(\Theta_n)_{/\operatorname{N}_U}$ via the left pushout of \lk{section*.1095}{Proposition\nobreakspace 8.8.18\null \nobreakspace\textup{{\textup  {(ii)}}\null }} and take fibres over the zero section $0\colon\operatorname{N}_U\to H_{(E,x_0)}$.
Using $H_{(E,x_0)}(\partial c_n)\xrightarrow{\simeq}\operatorname{N}_U(\partial c_n)$ and $H_{(E,x_0)}(c_n)\times_{\operatorname{N}_U(c_n)}Z_U\simeq\operatorname{Coind}_{Z_U}(E)$ (\lk{section*.1102}{Proposition\nobreakspace 8.8.21\null \nobreakspace\textup{{\textup  {(ii)}}\null }}), together with $K\simeq\fib_{p_U}(q_{Z_U})$ (\lk{section*.1096}{Proposition\nobreakspace 8.8.18\null \nobreakspace\textup{{\textup  {(iii)}}\null }}) and \lk{section*.1101}{Proposition\nobreakspace 8.8.21\null \nobreakspace\textup{{\textup  {(i)}}\null }}, yields
\begin{equations*}[rL]
  \fib_{\const_{x_0}}\bigl(E\xrightarrow{\ \const\ }\Map_{\Spa}(K,E)\bigr)
  &\simeq\fib_{0_{Z_U}\circ q_{Z_U}}\Bigl(q_{Z_U}^*\colon\Map_{\Spa_{/Z_U}}\bigl(Z_U,\operatorname{Coind}_{Z_U}(E)\bigr)\\
  &\qquad\longrightarrow\Map_{\Spa_{/Z_U}}\bigl(\abs{B'_{Z_U}},\operatorname{Coind}_{Z_U}(E)\bigr)\Bigr)
  \simeq\ast.
\end{equations*}
Now let $H\in\Seg(\Theta_n)$ and $f\in\Map_{\Seg(\Theta_n)}(\operatorname{N}_U,H)$, put $b=f(p_U)|_{\partial c_n}$, and let $E=\fib_b(H(c_n)\to H(\partial c_n))$, pointed at $x_0=(f(p_U),\id_b)$.
By the right pushout in \lk{section*.1095}{Proposition\nobreakspace 8.8.18\null \nobreakspace\textup{{\textup  {(ii)}}\null }}, the fibre over $f$ of $\Map_{\Seg(\Theta_n)}(\Lseg_{\Theta_n}((\yo U)|_{\Theta_n}),H)\to\Map_{\Seg(\Theta_n)}(\operatorname{N}_U,H)$ is $\fib_{\const_{x_0}}(E\xrightarrow{\const}\Map_{\Spa}(K,E))\simeq\ast$.
By Yoneda in $\Seg(\Theta_n)$, $\Lseg_{\Theta_n}((\yo U)|_{\Theta_n})\xrightarrow{\simeq}\operatorname{N}_U$, completing the induction.
\end{proof}

\begin{corollary}[Restriction to $\Theta_n$ commutes with Segalification]
\label{cor:actnec-restriction-commutes-segalification}
Let $n\geq0$.
Right Kan extension $\Ran_{\Theta_n}\colon\Seg(\Theta_n)\to\Seg(\Mol_n^+)$ is inverse to the restriction equivalence $(-)|_{\Theta_n}\colon\Seg(\Mol_n^+)\xrightarrow{\simeq}\Seg(\Theta_n)$ obtained from \lk{theorem.7.4.7}{Theorem\nobreakspace 7.4.7\null } and \lk{section*.526}{Theorem\nobreakspace 5.4.1\null \nobreakspace\textup{{\textup  {(ii)}}\null }} via \lk{section*.776}{Proposition\nobreakspace 7.3.15\null \nobreakspace\textup{{\textup  {(iii)}}\null }}, and there is a natural equivalence
\[
  (\Lseg F)|_{\Theta_n}\simeq\Lseg_{\Theta_n}(F|_{\Theta_n})
  \qquad\bigl(F\in\PSh(\Mol_n^+)\bigr).
\]
\end{corollary}
\begin{proof}[prf:actnec-restriction-commutes-segalification]
For every $H\in\Seg(\Theta_n)$ and $U\in\Mol_n^+$, adjunction and \lk{proposition.8.8.22}{Proposition\nobreakspace 8.8.22\null } give
\[
  (\Ran_{\Theta_n}H)(U)\simeq\Map_{\PSh(\Theta_n)}\bigl((\yo U)|_{\Theta_n},H\bigr)\simeq\Map_{\Seg(\Theta_n)}(\operatorname{N}_U,H),
\]
naturally in $U$ and $H$.
Write $j\colon\Theta_n\hookrightarrow\underline{\Mol}_n$ for the underlying globular inclusion.
By the presheaf Kan formula, the last space is $(\rho_n^*\Ran_jH)(U)$.
Since $\rho_nj_\Theta\simeq j$ (\lk{section*.776}{Proposition\nobreakspace 7.3.15\null \nobreakspace\textup{{\textup  {(iii)}}\null }}), \lk{theorem.7.4.7}{Theorem\nobreakspace 7.4.7\null } and \lk{section*.526}{Theorem\nobreakspace 5.4.1\null \nobreakspace\textup{{\textup  {(ii)}}\null }} identify $\rho_n^*\Ran_j$ as inverse to $j_\Theta^*=(-)|_{\Theta_n}$ on Segal presheaves.
In particular, $\Ran_{\Theta_n}$ lands in $\Seg(\Mol_n^+)$.
Hence for every $F\in\PSh(\Mol_n^+)$ and $H\in\Seg(\Theta_n)$,
\begin{equations*}[rL]
  \Map_{\Seg(\Theta_n)}\bigl((\Lseg F)|_{\Theta_n},H\bigr)
  &\simeq\Map_{\Seg(\Mol_n^+)}(\Lseg F,\Ran_{\Theta_n}H)\\
  &\simeq\Map_{\PSh(\Mol_n^+)}(F,\Ran_{\Theta_n}H)
  \simeq\Map_{\PSh(\Theta_n)}(F|_{\Theta_n},H),
\end{equations*}
identifying $(\Lseg F)|_{\Theta_n}\simeq\Lseg_{\Theta_n}(F|_{\Theta_n})$.
\end{proof}

\begin{remark}[Right Kan extension and decompositions]
\label{rem:actnec-right-kan-literature}
For $n$ admitting a nonglobular molecule $U$, an active arrow $c_n\actto U$ cannot lift to an active arrow of $\Theta_n$ with the same target, so the criterion by unique lifting of active arrows does not apply to \lk{corollary.8.8.23}{Corollary\nobreakspace 8.8.23\null }
(\cite[{Right Kan extension criterion}]{CH21}).
The contractibility calculation in \lk{proposition.8.8.22}{Proposition\nobreakspace 8.8.22\null } is a space-valued analogue of the contractibility theorem that Campion states for decomposition posets of composite cells of torsion-free complexes
(\cite[{Theorem~A}]{Cam23c}).
\end{remark}

Combining the globular Segal condition (\lk{theorem.8.7.45}{Theorem\nobreakspace 8.7.45\null }) with \lk{corollary.8.8.23}{Corollary\nobreakspace 8.8.23\null } yields the one-step necklace equivalence on $\Theta_n$.

\begin{theorem}[The necklace formula on globular sums]
\label{thm:actnec-necklace}
Let $n\geq0$ and let $F\in\PSh(\Mol_n^+)$.
\begin{enumerate}[label=\textup{(\roman*)}]
  \item\ilb{item:actnec-necklace-globular}
  The canonical comparison induces an equivalence
  \[
    (\NecOp F)|_{\Theta_n}\xrightarrow{\ \simeq\ }(\Lseg F)|_{\Theta_n}.
  \]
  \item\ilb{item:actnec-necklace-colimits}
  There is a natural equivalence
  \[
    \Ran_{\Theta_n}\bigl((\NecOp F)|_{\Theta_n}\bigr)\simeq\Lseg F.
  \]
\end{enumerate}
\end{theorem}
\begin{proof}[prf:actnec-necklace]
\emph{Assertion~\lk{section*.1106}{\textup{{\textup  {(i)}}\null }}.}
By \lk{section*.1072}{Theorem\nobreakspace 8.7.45\null \nobreakspace\textup{{\textup  {(ii)}}\null }}, $(\NecOp F)|_{\Theta_n}$ lies in $\Seg(\Theta_n)$.
By \lk{proposition.8.3.14}{Proposition\nobreakspace 8.3.14\null }, the comparison $\NecOp F\to\Lseg F$ is a $\Seg(\Mol_n^+)$-equivalence.
Restricting to $\Theta_n$ and applying \lk{corollary.8.8.23}{Corollary\nobreakspace 8.8.23\null } therefore yields equivalences
\[
  (\NecOp F)|_{\Theta_n}
  \simeq\Lseg_{\Theta_n}\bigl((\NecOp F)|_{\Theta_n}\bigr)
  \xrightarrow{\ \simeq\ }\Lseg_{\Theta_n}\bigl((\Lseg F)|_{\Theta_n}\bigr)
  \simeq(\Lseg F)|_{\Theta_n}.
\]

\emph{Assertion~\lk{section*.1107}{\textup{{\textup  {(ii)}}\null }}.}
Applying $\Ran_{\Theta_n}$ to~\lk{section*.1106}{\textup{{\textup  {(i)}}\null }} via \lk{corollary.8.8.23}{Corollary\nobreakspace 8.8.23\null } gives
\[
  \Ran_{\Theta_n}\bigl((\NecOp F)|_{\Theta_n}\bigr)\simeq\Ran_{\Theta_n}\bigl((\Lseg F)|_{\Theta_n}\bigr)\simeq\Lseg F.
\]
\end{proof}

For $n=1$ the probe-gluing tower of \lk{definition.8.7.38}{Definition\nobreakspace 8.7.38\null } over $[m]$ glues the $m$ edge probes along their endpoint labels.
With $F=\ast$ and ordinary necklaces on the edges of $[m]$, gluing sends $(T_1,\ldots,T_m)\in\Nec^m$ to $T_1\vee\cdots\vee T_m$ with the indicated cuts.
This gives the fully faithful initial functor $J_m$ of \lk{section*.123}{Proof of\space Proposition\nobreakspace 2.2.4\null } (\cite[{Necklace decomposition}]{BS25}).

\begin{example}[Dimension one recovers the necklace formula of Barkan--Steinebrunner]
\label{ex:actnec-necklaces-dimension-one}
For $n=1$, under $\Mol_1^+\simeq\Delta$ (\lk{corollary.7.3.17}{Corollary\nobreakspace 7.3.17\null }), an active morphism $f\colon[r]\actto[s]$ has atomic slice consisting of the vertices $0,\ldots,r$ and consecutive edges $\{i-1,i\}$ ($1\leq i\leq r$).
Their inert images under $f$ are $\{f(i)\}$ and $[f(i-1),f(i)]$ of length $d_i=f(i)-f(i-1)$, and they form the necklace $N_f\simeq\Delta^{d_1}\vee\cdots\vee\Delta^{d_r}\to\Delta^s$ (deleting zero-length beads, or $\Delta^0$ for $s=0$) of \lk{definition.2.2.2}{Definition\nobreakspace 2.2.2\null }.
For necklaces $N\to\Delta^s$ and $N'\to\Delta^{s'}$, restriction $\Map(\Delta^s,\Delta^{s'})\to\Map(N,\Delta^{s'})$ is an equivalence by \lk{proposition.8.3.13}{Proposition\nobreakspace 8.3.13\null }, since $\Delta^{s'}$ lies in $\Seg(\Delta)$.
The pullback of \lk{lemma.8.3.2}{Lemma\nobreakspace 8.3.2\null } therefore identifies maps of augmented necklaces with $\Map_{\PSh(\Delta)}(N,N')$.
Thus forgetting augmentations embeds $\cN_1$ fully faithfully into $\PSh(\Delta)$ onto the full subcategory of necklaces.
At $[1]$, every ordinal $[s]$ receives a unique active map $[1]\actto[s]$ ($0\mapsto0$, $1\mapsto s$), and a map of necklaces $N_f\to N_{f'}$ covers an active map $g\colon[s]\actto[s']$ under $[1]$ if and only if it preserves the initial and terminal vertices (as augmentations are bijective on vertices).
Hence forgetting augmentations yields $\cJ_{\Act}([1])\xrightarrow{\simeq}\Nec$, and \lk{corollary.8.3.26}{Corollary\nobreakspace 8.3.26\null } with \lk{section*.1106}{Theorem\nobreakspace 8.8.25\null \nobreakspace\textup{{\textup  {(i)}}\null }} reproduces the formula
\[
  (\Lseg_\Delta F)([1])\simeq(\NecOp F)([1])\simeq\colim_{T\in\Nec^{\op}}\Map_{\PSh(\Delta)}(T,F)
\]
of \cite[{Theorem~A}]{BS25}.
In dimension one the comparison in \lk{proposition.8.8.22}{Proposition\nobreakspace 8.8.22\null } is the base case, with $\Theta_1\simeq\Mol_1^+$.
The formula at $[1]$ thus follows from the necklace calculus and \lk{theorem.8.7.45}{Theorem\nobreakspace 8.7.45\null }.
\end{example}

\section{The exact locus}\label{sec:actnec-exact-locus}

One step of the necklace functor computes Segalification exactly at the $1$-discrete molecules (\lk{theorem.8.9.8}{Theorem\nobreakspace 8.9.8\null }), and colimits in $\Seg(\Theta_n)$ take one step (\lk{corollary.8.9.9}{Corollary\nobreakspace 8.9.9\null }).
At other molecules, $(\Lseg F)(P)$ is still computed by $n$ pullbacks (\lk{corollary.8.9.10}{Corollary\nobreakspace 8.9.10\null }).

\begin{construction}[Parallel-edge graphs and restriction to constant chains]
\label{con:actnec-parallel-edge-graphs}
For $m,r\geq0$, let $\operatorname{Par}_{m,r}$ be the free $1$-category on vertices $0,\ldots,m$ with $r+1$ parallel edges $e_{i,0},\ldots,e_{i,r}\colon i-1\to i$ ($1\leq i\leq m$).
For a monotone map $\alpha\colon[m]\to[m']$, the functor $\operatorname{Par}_{m,r}\to\operatorname{Par}_{m',r}$ sends the vertex $i$ to $\alpha(i)$.
It sends $e_{i,t}$ to the path of edges of index $t$ from $\alpha(i-1)$ to $\alpha(i)$, with the empty path the identity.
Concatenation of paths with the same index proves functoriality in $\alpha$.
For a quasicategory $S\in\sSet$ with $S([0])=\{\ast\}$, define a simplicial set $\operatorname{Par}_r(S)$ by
\[
  \operatorname{Par}_r(S)([m])=\Hom_{\sSet}\bigl(\mathrm{N}(\operatorname{Par}_{m,r}),S\bigr),
\]
and let $\operatorname{res}_r\colon\operatorname{Par}_r(S)\to S^{r+1}$ be the restriction map along the $r+1$ constant-index chains $\Delta^m\to\mathrm{N}(\operatorname{Par}_{m,r})$.
\end{construction}

\begin{lemma}[Restriction to constant chains of parallel-edge graphs is a trivial fibration]
\label{lem:actnec-parallel-graph-trivial-fibration}
Let $r\geq0$ and let $S\in\sSet$ be a quasicategory with $S([0])=\{\ast\}$, with $\operatorname{Par}_r(S)$ and $\operatorname{res}_r$ as in \lk{construction.8.9.1}{Construction\nobreakspace 8.9.1\null }.
Then:
\begin{enumerate}[label=\textup{(\roman*)}]
  \item\ilb{item:actnec-parallel-graph-kan}
  $\operatorname{res}_r\colon\operatorname{Par}_r(S)\to S^{r+1}$ is a trivial Kan fibration of simplicial sets and is a bijection in simplicial degrees $0$ and $1$;
  \item\ilb{item:actnec-parallel-graph-segal}
  $\Lseg_\Delta(\operatorname{res}_r)\colon\Lseg_\Delta\bigl(\operatorname{Par}_r(S)\bigr)\to(\Lseg_\Delta S)^{r+1}$ is an equivalence in $\Seg(\Delta)$.
\end{enumerate}
\end{lemma}
\begin{proof}[prf:actnec-parallel-graph-trivial-fibration]
\emph{Assertion~\lk{section*.1109}{\textup{{\textup  {(i)}}\null }}.}
At $m=0$, $\mathrm{N}(\operatorname{Par}_{0,r})=\Delta^0$ gives $\operatorname{Par}_r(S)([0])=\{\ast\}=S([0])^{r+1}$; at $m=1$, $\mathrm{N}(\operatorname{Par}_{1,r})=\bigvee_{t=0}^r\Delta^1$ glued at $\{0,1\}$ gives $\operatorname{Par}_r(S)([1])=S([1])^{r+1}$.
Hence $\operatorname{res}_r$ is a bijection in degrees $0$ and $1$, and lifts against $\partial\Delta^m\to\Delta^m$ for $m\leq1$.

\emph{Step~1: The lifting problem is extension from $A_m$.}
Fix $m\geq2$.
A nondegenerate $d$-simplex $\tau$ of $\mathrm{N}(\operatorname{Par}_{m,r})$ is uniquely specified by its strictly increasing vertex set $V(\tau)=\{i_0<\cdots<i_d\}\subseteq\{0,\ldots,m\}$ and its edge-index word $w(\tau)=(w_{i_0+1},\ldots,w_{i_d})\in\{0,\ldots,r\}^{i_d-i_0}$.
The lifting problem for $\partial\Delta^m\to\Delta^m$ against $\operatorname{res}_r$ is equivalent to extending a map into $S$ along the subcomplex inclusion $A_m\to\mathrm{N}(\operatorname{Par}_{m,r})$, where $A_m$ is the union of the images of $d^0,\ldots,d^m\colon\mathrm{N}(\operatorname{Par}_{m-1,r})\to\mathrm{N}(\operatorname{Par}_{m,r})$ and the $r+1$ constant-word chains $\Delta^m_0,\ldots,\Delta^m_r$.

\emph{Step~2: The missing simplices pair along an inner face.}
A nondegenerate simplex $\tau=(V,w)$ lies outside $A_m$ if and only if $0,m\in V$, $w=(w_1,\ldots,w_m)$ is non-constant---so its change set $C(w)=\{j\in\{1,\ldots,m-1\}:w_j\neq w_{j+1}\}$ is nonempty---and $\{0,\ldots,m\}\setminus C(w)\subseteq V$.
Putting $j_*(w)=\min C(w)\in\{1,\ldots,m-1\}$, adding or removing $j_*(w)$ partitions the missing simplices into pairs $\{(V,w),(V^+,w)\}$ with $j_*(w)\notin V$ and $V^+=V\cup\{j_*(w)\}$.

When $r=0$, there is no nonconstant word and hence no missing simplex.

\emph{Step~3: The pairs attach in increasing dimension.}
Attach the pairs to $A_m$ in order of increasing $\# V$.
For a pair $((V,w),(V^+,w))$, put $d=\# V^+-1$ and let $q$ be the position of $j_*(w)$ in $V^+$, where $0<q<d$.
A face $\partial_p(V^+,w)$ with $p\neq q$ is in $A_m$ if it deletes an endpoint or a vertex outside $C(w)$.
If it deletes another change vertex $j\in C(w)\setminus\{j_*(w)\}$, its pair has lower vertex set $V\setminus\{j\}$ and has already been attached.
Thus $A_m\to\mathrm{N}(\operatorname{Par}_{m,r})$ is a finite composite of pushouts of inner horn inclusions $\Lambda^d_q\to\Delta^d$ ($0<q<d$); since $S$ is a quasicategory, every map $A_m\to S$ extends to $\mathrm{N}(\operatorname{Par}_{m,r})\to S$, proving~\lk{section*.1109}{\textup{{\textup  {(i)}}\null }}.

\emph{Assertion~\lk{section*.1110}{\textup{{\textup  {(ii)}}\null }}.}
By~\lk{section*.1109}{\textup{{\textup  {(i)}}\null }}, $\operatorname{res}_r$ is a trivial Kan fibration, hence a categorical equivalence, and it is bijective on vertices.
Thus \lk{lemma.2.2.5}{Lemma\nobreakspace 2.2.5\null } and \lk{proposition.A.5.4}{Proposition\nobreakspace A.5.4\null } give $\Lseg_\Delta\bigl(\operatorname{Par}_r(S)\bigr)\simeq\Lseg_\Delta(S^{r+1})\simeq(\Lseg_\Delta S)^{r+1}$, using finite-product preservation for the last equivalence.
\end{proof}

\begin{construction}[Coherent and strict bar constructions]
\label{con:actnec-bar-constructions}
Let $k\geq1$.
\begin{enumerate}[label=\textup{(\arabic*)}]
  \item\ilb{item:actnec-bar-constructions-coherent}
  Let $B\in\CMon(\PSh(\Delta))$ have $B([0])\simeq\ast$.
  View it as a Segal functor $\Fin_*\to\PSh(\Delta)$ whose inert projections identify its value at $\langle r\rangle$ with $B^r$.
  Define the \emph{coherent $(k-1)$-fold bar} $\operatorname{Bar}_\Phi^{k-1}(B)\in\Fun((\Delta^{\op})^k,\Spa)$ by precomposition in the first $k-1$ variables with the Segal cut functor $\Phi_{k-1}\colon(\Delta^{\op})^{k-1}\to\Fin_*$ of \lk{construction.2.3.6}{Construction\nobreakspace 2.3.6\null }.
  Take $\Phi_0=\const_{\langle1\rangle}$ when $k=1$.
  Its value is
  \[
    \operatorname{Bar}_\Phi^{k-1}(B)(m_1,\ldots,m_k)
    \simeq B([m_k])^{\Phi_{k-1}^\circ(m_1,\ldots,m_{k-1})}
    \simeq B([m_k])^{m_1\cdots m_{k-1}}.
  \]
  \item\ilb{item:actnec-bar-constructions-strict}
  Let $d\geq2$ and let $A\in\CMon(\PSh_{\Set}(\Theta_{d-1}))$ be strict with $A(c_0)=\{\ast\}$.
  Its \emph{strict $\Theta$-bar} $\operatorname{Bar}(A)\in\CMon(\PSh_{\Set}(\Theta_d))$ has values
  \[
    \operatorname{Bar}(A)\bigl([m;\omega_1,\ldots,\omega_m]\bigr)=\prod_{i=1}^m A(\omega_i).
  \]
  A morphism $[m;\omega_1,\ldots,\omega_m]\to[m';\omega'_1,\ldots,\omega'_{m'}]$ in $\Theta_d=\Delta\wr\Theta_{d-1}$ has outer map $\alpha\colon[m]\to[m']$ and component maps $u_{i,j}\colon\omega_i\to\omega'_j$ for $\alpha(i-1)<j\leq\alpha(i)$.
  For $\mathbf a=(a_1,\ldots,a_{m'})$ in the target object's product, its restriction is the tuple with $i$-th entry
  \[
     \prod_{\alpha(i-1)<j\leq\alpha(i)} A(u_{i,j})(a_j)\in A(\omega_i).
  \]
  The product over an empty interval is the monoid unit.
\end{enumerate}
\end{construction}

\begin{lemma}[Coherent bars of reduced complete commutative Segal monoids are complete]
\label{lem:actnec-coherent-bar-complete}
Let $k\geq1$ and let $H_1\in\CMon(\Seg(\Delta))$ be a reduced complete Segal space ($H_1([0])\simeq\ast$).
Then $\operatorname{Bar}_\Phi^{k-1}(H_1)$ (\lk{section*.1112}{Construction\nobreakspace 8.9.3\null \nobreakspace\textup{{\textup  {(1)}}\null }}) represents an object $H_k\in\Catn{k}\hookrightarrow\Seg(\Theta_k)$ satisfying $\delta_k^*(H_k)\simeq\operatorname{Bar}_\Phi^{k-1}(H_1)$, $H_k(c_j)\simeq\ast$ for $0\leq j<k$, and $H_k(c_k)\simeq H_1([1])$.
\end{lemma}
\begin{proof}[prf:actnec-coherent-bar-complete]
For $1\leq j<k$, put $M=H_1([m_k])^{\prod_{i<k,\,i\neq j}m_i}$.
By \lk{section*.1112}{Construction\nobreakspace 8.9.3\null \nobreakspace\textup{{\textup  {(1)}}\null }}, the $j$-th row of $\operatorname{Bar}_\Phi^{k-1}(H_1)$ has value $M^s$ at $[s]$, and its consecutive-edge maps are the $s$ projections.
Thus it is reduced and Segal.
In coordinate $k$, $\operatorname{Bar}_\Phi^{k-1}(H_1)$ is a finite power of the reduced Segal space $H_1$, hence reduced and Segal.
By \lk{definition.1.1.13}{Definition\nobreakspace 1.1.13\null }, the test rows in the directions $j<k$ have $m_k=0$, hence are terminal.
The rows in direction $k$ are finite powers of $H_1$, and they are complete since both sides of the test in \lk{proposition.A.3.12}{Proposition\nobreakspace A.3.12\null } preserve products.
Hence $\operatorname{Bar}_\Phi^{k-1}(H_1)$ is a complete reduced $k$-fold Segal space, so \lk{theorem.A.3.6}{Theorem\nobreakspace A.3.6\null } and \lk{proposition.5.3.7}{Proposition\nobreakspace 5.3.7\null } yield $H_k\in\Catn{k}\hookrightarrow\Seg(\Theta_k)$ with the stated globe values.
\end{proof}

\begin{lemma}[Segalification of the iterated bar of a coinduced quasicategory]
\label{lem:actnec-obstruction-segalification}
Let $n\geq3$ and $1\leq k\leq n-2$.
Let $Q\in\CMon(\sSet)$ be a strict commutative monoid whose underlying simplicial set is a quasicategory with $Q([0])=\{\ast\}$ such that $H_1=\Lseg_\Delta(Q)\in\CMon(\Seg(\Delta))$ is complete, and let $H_k\in\Catn{k}\hookrightarrow\Seg(\Theta_k)$ be the object of \lk{lemma.8.9.4}{Lemma\nobreakspace 8.9.4\null }.
Set
\[
  B_0=(\iota_{1,\Theta}^{n-k+1})_*^{\PSh}(Q)\in\CMon\bigl(\PSh_{\Set}(\Theta_{n-k+1})\bigr),
  \qquad
  F_n^\Theta=\operatorname{Bar}^{k-1}(B_0)\in\PSh_{\Set}(\Theta_n)
\]
(\lk{notation.8.8.2}{Notation\nobreakspace 8.8.2\null }, \lk{section*.1113}{Construction\nobreakspace 8.9.3\null \nobreakspace\textup{{\textup  {(2)}}\null }}).
Then the map adjoint to $\delta_k^*((\iota_{k,\Theta}^n)^*F_n^\Theta)\simeq\operatorname{Bar}_\Phi^{k-1}(Q)\to\operatorname{Bar}_\Phi^{k-1}(H_1)\simeq\delta_k^*H_k$ induces an equivalence in $\Seg(\Theta_n)$,
\[
  \Lseg_{\Theta_n}(F_n^\Theta)\xrightarrow{\ \simeq\ }(\iota_{k,\Theta}^n)_*^{\Seg}(H_k).
\]
\end{lemma}
\begin{proof}[prf:actnec-obstruction-segalification]
\emph{Step~1: The strict bar is evaluated by parallel-edge graphs.}
By definition of right Kan extension along $\iota_{1,\Theta}^{n-k+1}\colon\Delta=\Theta_1\hookrightarrow\Theta_{n-k+1}$,
\[
  B_0(\theta)=\Hom_{\sSet}\bigl((\iota_{1,\Theta}^{n-k+1})^*y_{\Theta_{n-k+1}}(\theta),Q\bigr).
\]
On $\theta=\delta_{n-k+1}(m,r,m_{k+2},\ldots,m_n)$, we have $(\iota_{1,\Theta}^{n-k+1})^*y_{\Theta_{n-k+1}}(\theta)\cong\mathrm{N}(\operatorname{Par}_{m,r})$, giving $B_0(\theta)=\operatorname{Par}_r(Q)([m])$ (\lk{construction.8.9.1}{Construction\nobreakspace 8.9.1\null }).
Under $\delta_n^*$, the value $(\delta_n^*F_n^\Theta)(m_1,\ldots,m_n)$ is $\{\ast\}$ whenever $m_j=0$ for some $j\leq k$, and equals $(\operatorname{Par}_{m_{k+1}}(Q)([m_k]))^{m_1\cdots m_{k-1}}$ otherwise.
In particular, restricting to $m_{k+1}=\cdots=m_n=0$ yields $\delta_k^*((\iota_{k,\Theta}^n)^*F_n^\Theta)\simeq\operatorname{Bar}_\Phi^{k-1}(Q)$.

\emph{Step~2: On reduced diagrams, $U_n$ represents the right adjoint to restriction to the first $k$ coordinates at $\delta_k^*H_k$.}
Let $p_{>k+1}\colon(\Delta^{\op})^n\to(\Delta^{\op})^{k+1}$ project onto the first $k+1$ coordinates, let $j_k\colon(\Delta^{\op})^k\hookrightarrow(\Delta^{\op})^{k+1}$ insert $m_{k+1}=0$, and put $U_n=p_{>k+1}^*((j_k)_*(\delta_k^*H_k))\in\Fun((\Delta^{\op})^n,\Spa)$.
Pointwise right Kan extension along $j_k$ takes the power of $\delta_k^*H_k(m_1,\ldots,m_k)$ indexed by the $m_{k+1}+1$ vertices of $[m_{k+1}]$.
Thus $U_n(m_1,\ldots,m_n)\simeq\ast$ if $m_j=0$ for some $j\leq k$, and otherwise
\[
  U_n(m_1,\ldots,m_n)\simeq H_1([m_k])^{m_1\cdots m_{k-1}(m_{k+1}+1)}.
\]
Thus $U_n$ is reduced and Segal in all $n$ directions (the \v{C}ech nerve in coordinate $k+1$ and constant in coordinates $>k+1$), so $U_n\in\cS_n$.
For every reduced $n$-fold simplicial space $Y\in\Fun((\Delta^{\op})^n,\Spa)$, constancy of $Y_{-,0,-}$ in coordinates $>k+1$ and weak contractibility of $\Delta^{\op}$ give $j_k^*((p_{>k+1})_!Y)\simeq Y_{-,0,\ldots,0}$.
By the adjunctions $(p_{>k+1})_!\dashv p_{>k+1}^*$ and $j_k^*\dashv(j_k)_*$, we obtain for every reduced $Y\in\Fun((\Delta^{\op})^n,\Spa)$ an equivalence
\[
  \Map_{\Fun((\Delta^{\op})^n,\Spa)}(Y,U_n)
  \simeq\Map_{\Fun((\Delta^{\op})^k,\Spa)}\bigl(Y_{-,0,\ldots,0},\delta_k^*H_k\bigr).
\]
Since $\cS_n\hookrightarrow\Fun((\Delta^{\op})^n,\Spa)$ and $\cS_k\hookrightarrow\Fun((\Delta^{\op})^k,\Spa)$ are full subcategories containing $U_n$ and $\delta_k^*H_k$, for every $Y\in\cS_n$ this restricts to an equivalence
\[
  \Map_{\cS_n}(Y,U_n)\simeq\Map_{\cS_k}\bigl(Y_{-,0,\ldots,0},\delta_k^*H_k\bigr),
\]
identifying $U_n\simeq\delta_n^*((\iota_{k,\Theta}^n)_*^{\Seg}(H_k))$ under \lk{proposition.5.3.7}{Proposition\nobreakspace 5.3.7\null }.

\emph{Step~3: The $k$-th directional Segalification is an equivalence.}
The localization unit $\operatorname{Bar}_\Phi^{k-1}(Q)\to\operatorname{Bar}_\Phi^{k-1}(H_1)=\delta_k^*H_k$ therefore corresponds by the adjunction above to an explicit map $\delta_n^*F_n^\Theta\to U_n$, which on $(m_1,\ldots,m_n)$ with $m_1,\ldots,m_k\geq1$ is
\begin{equations*}[rL]
  \bigl(\operatorname{Par}_{m_{k+1}}(Q)([m_k])\bigr)^{m_1\cdots m_{k-1}}
  &\xrightarrow{\ (\operatorname{res}_{m_{k+1}})^{m_1\cdots m_{k-1}}\ }Q([m_k])^{m_1\cdots m_{k-1}(m_{k+1}+1)}\\
  &\longrightarrow H_1([m_k])^{m_1\cdots m_{k-1}(m_{k+1}+1)}.
\end{equations*}
Apply ordered directional Segalification $\Lseg_n\cdots\Lseg_1$ (\lk{lemma.8.8.1}{Lemma\nobreakspace 8.8.1\null }).
The source and target are Segal in the first $k-1$ coordinates by their bar formulas.
In each $k$-th row, the first arrow restricts to the constant-index paths.
Applying $\Lseg_k$ to both arrows gives an equivalence (\lk{section*.1110}{Lemma\nobreakspace 8.9.2\null \nobreakspace\textup{{\textup  {(ii)}}\null }}, \lk{proposition.A.5.4}{Proposition\nobreakspace A.5.4\null }).
The coordinates after $k$ are Segal in $U_n$.
Hence the adjoint comparison $\Lseg_{\Theta_n}(F_n^\Theta)\to(\iota_{k,\Theta}^n)_*^{\Seg}(H_k)$ is an equivalence in $\Seg(\Theta_n)$.
\end{proof}

\begin{proposition}[Higher-generator obstruction on set-valued presheaves]
\label{prop:actnec-higher-generator-obstruction}
Let $n\geq3$ and let $X\in\Mol_n$ be an $n$-molecule such that $\Gen_k(X)$ is not discrete for some $1\leq k\leq n$ (necessarily $1\leq k\leq n-2$ by \lk{section*.321}{Theorem\nobreakspace 3.4.7\null \nobreakspace\textup{{\textup  {(i)}}\null }}).
Then there exists a set-valued ($0$-truncated) presheaf $F\in\PSh_{\Set}(\Mol_n^+)$ such that the canonical comparison
\[
  (\NecOp F)(X)\longrightarrow(\Lseg F)(X)
\]
is not surjective on $\pi_0$.
\end{proposition}
\begin{proof}[prf:actnec-higher-generator-obstruction]
Choose a non-contractible connected component $Z_0\subseteq\Gen_k(X)$ and let $K=\Sing(Z_0)$ be its singular Kan complex, so that $\abs{K}\simeq Z_0$.

\emph{Step~1: the square-zero monoid and its mapping space.}
Let $\mathbb{M}_3=\{\id_\ast,u,0\}$ be the $3$-element commutative monoid with unit $\id_\ast$ and $u^2=u\cdot0=0^2=0$.
Define a $1$-object Kan-enriched category $\cM_K$ with single object $\ast$, hom Kan complex $\cM_K(\ast,\ast)=\{\id_\ast\}\amalg K\amalg\{0\}$, and strictly associative, unital, commutative multiplication in which $\id_\ast$ is the unit and every product of two elements in $K\amalg\{0\}$ equals $0$.
Its homotopy coherent nerve $Q_K=\mathrm{N}_{\mathrm{coh}}(\cM_K)\in\sSet$ \cite[{Definition~2.4.3.5, \href{https://kerodon.net/tag/00KS}{Tag\nobreakspace 00KS}}]{Lur18} is a strict commutative monoid in $\sSet$ (since $\mathrm{N}_{\mathrm{coh}}$ preserves finite products) with $Q_K([0])=\{\ast\}$, a strict monoid homomorphism $Q_K\to\mathrm{N}(\mathbb{M}_3)$ collapsing $K$ to $u$, and is a quasicategory \cite[{Theorem~2.4.5.1, \href{https://kerodon.net/tag/00LJ}{Tag\nobreakspace 00LJ}}]{Lur18}.
Put $H_1=\Lseg_\Delta(Q_K)\in\CMon(\Seg(\Delta))$ (\lk{proposition.A.5.4}{Proposition\nobreakspace A.5.4\null }).
By \lk{proposition.2.2.4}{Proposition\nobreakspace 2.2.4\null }, Segalification preserves the single vertex.
The completion $\widehat H_1$ presents $Q_K$ by \cite[{Theorem~4.11}]{JT07}, since the Segalification unit is also a complete Segal equivalence.
By \lk{proposition.A.3.13}{Proposition\nobreakspace A.3.13\null }, $H_1\to\widehat H_1$ induces an equivalence on the derived endpoint fibres at the unique vertex, and the source fibre is $H_1([1])$ since $H_1([0])\simeq\ast$.
Thus $H_1([1])$ is the endomorphism space of the vertex in the $\infty$-category presented by $Q_K$.
For the fibrant simplicial category $\cM_K$, the coherent nerve comparison \cite[{Theorem~4.6.7.5, \href{https://kerodon.net/tag/01LE}{Tag\nobreakspace 01LE}}]{Lur18} therefore gives a natural equivalence
\[
  H_1([1])\simeq\cM_K(\ast,\ast)\simeq\{\id_\ast\}\amalg Z_0\amalg\{0\}.
\]
Naturality for $\cM_K\to\mathbb{M}_3$ identifies the middle summand with the fibre over $u$; write $\alpha\colon Z_0\to H_1([1])$ for its inclusion.
Only the identity component is invertible, and that component is contractible, so $H_1$ is complete.

\emph{Step~2: set-valued presheaf $F$ and its Segalification.}
Let $H_k\in\Catn{k}\hookrightarrow\Seg(\Theta_k)$ be the complete $k$-fold Segal space of \lk{lemma.8.9.4}{Lemma\nobreakspace 8.9.4\null }, and let $F_n^\Theta\in\PSh_{\Set}(\Theta_n)$ be as in \lk{lemma.8.9.5}{Lemma\nobreakspace 8.9.5\null } for $Q=Q_K$.
Set $M'=\Lseg_{\Theta_n}(F_n^\Theta)\in\Seg(\Theta_n)$.
By \lk{lemma.8.9.5}{Lemma\nobreakspace 8.9.5\null }, $M'\xrightarrow{\simeq}(\iota_{k,\Theta}^n)_*^{\Seg}(H_k)$ in $\Seg(\Theta_n)$.

Put $G=\Ran_{\Theta_n}(M')\in\Seg(\Mol_n^+)$ (\lk{corollary.8.8.23}{Corollary\nobreakspace 8.8.23\null }).
For every $Y\in\Mol_n^+$, the restriction $(\iota_{k,\Theta}^n)^*(\operatorname{N}_Y)$ is equivalent to $N_{\Theta_k}(\Free(\Gen(Y)_{\leq k}))$ (\lk{corollary.2.4.1}{Corollary\nobreakspace 2.4.1\null }).
Since $N_{\Theta_k}(\Free(\Gen(Y)_{\leq k}))$ and $H_k$ are both complete in $\Seg(\Theta_k)$ with $H_k(c_j)\simeq\ast$ for $j<k$,
\[
  G(Y)
  \simeq\Map_{\Seg(\Theta_n)}(\operatorname{N}_Y,M')
  \simeq\Map_{\Catn{k}}\bigl(\Free(\Gen(Y)_{\leq k}),H_k\bigr)
  \simeq\Map_{\Spa}\bigl(\Gen_k(Y),H_1([1])\bigr).
\]
Now set $F=\Ran_{\Theta_n}(F_n^\Theta)\in\PSh_{\Set}(\Mol_n^+)$, which is set-valued because $F_n^\Theta$ is $0$-truncated.
Since $F|_{\Theta_n}\simeq F_n^\Theta$, restriction commutes with Segalification and its inverse on Segal objects is $\Ran_{\Theta_n}$ (\lk{corollary.8.8.23}{Corollary\nobreakspace 8.8.23\null }).
Hence right Kan extension of the unit $F_n^\Theta\to M'$ induces an equivalence $\Lseg F\xrightarrow{\simeq}G$.

\emph{Step~3: probed data factor through a discrete monoid.}
Let $f^*\in G(X)$ send $Z_0$ by $\alpha$ and every other component of $\Gen_k(X)$ to $\id_\ast$.
Its restriction to $Z_0$ is not nullhomotopic, since it identifies $Z_0$ with a non-contractible component of $H_1([1])$.

Consider a generalized active probe $(X\xactto[a]B,\,W\to \yo B,\,\lambda\colon W\to F)$ representing a component of $(\NecOp F)(X)$ (\lk{corollary.8.3.26}{Corollary\nobreakspace 8.3.26\null }).
The map $W\to F\to G$ extends to $g\in G(B)$ since $W\to \yo B$ is a Segal equivalence (\lk{corollary.8.3.20}{Corollary\nobreakspace 8.3.20\null }).
Its image in $G(X)$ is $a^*g$.
By \lk{proposition.3.3.4}{Proposition\nobreakspace 3.3.4\null } and \lk{proposition.7.2.38}{Proposition\nobreakspace 7.2.38\null }, each $z\in Z_0\subseteq\Gen_k(X)$ determines $\sigma(z)\colon J_k^nc_k\actto A_z\inertto X$; active--inert factorization of $a\circ\sigma(z)$ yields a space-indexed family $J_k^nc_k\actto D_z\xinertto[j_z]B$ ($z\in Z_0$).
By \lk{section*.878}{Proposition\nobreakspace 8.2.36\null \nobreakspace\textup{{\textup  {(ii)}}\null }} and \lk{section*.278}{Theorem\nobreakspace 3.2.3\null \nobreakspace\textup{{\textup  {(iv)}}\null }}, each successive identity extension on active molecules has cosieve image.
Descending the active factor from $J_k^nc_k$ one dimension at a time gives $D_z\simeq J_k^n\widetilde D_z$ with $\widetilde D_z\in\Mol_k$, naturally in $z$.
We write $\rho_k\widetilde D_z$ for its realization in dimension $k$ and $p_{\widetilde D_z}\colon c_k\to\rho_k\widetilde D_z$ for its mark.
By \lk{section*.321}{Theorem\nobreakspace 3.4.7\null \nobreakspace\textup{{\textup  {(i)}}\null }}, the fibres $E_z=\Gen_k(D_z)$ are finite discrete sets forming a finite covering space $p\colon E\to Z_0$.
By \lk{proposition.7.2.38}{Proposition\nobreakspace 7.2.38\null } and \lk{lemma.8.3.24}{Lemma\nobreakspace 8.3.24\null }, each $(z,v)\in E$ yields a contractibly unique inert $k$-atom occurrence $A_{(z,v)}\inertto D_z\inertto B$ lifted along $\yo A_{(z,v)}\to W\xrightarrow{\lambda}F$; evaluating at the mark of $A_{(z,v)}$ gives
\[
  \psi\colon E\longrightarrow F(J_k^nc_k)=F_n^\Theta(c_k)=Q_K([1]),
\]
with $Q_K([1])$ discrete.

Let $L$ be the ordinary free commutative monoid on $Q_K([1])=\cM_K(\ast,\ast)_0$, and denote its generator at $x$ by $[x]$.
Sending $[x]$ to $x$ defines a strict enriched commutative monoid functor $\Bdeloop{1}L\to\cM_K$.
Applying $\mathrm{N}_{\mathrm{coh}}$, $\Lseg_\Delta$, and $\operatorname{Bar}_\Phi^{k-1}$ gives a functor $h\colon\Bdeloop{k}L\to H_k$ in $\Catn{k}$.
Here $\Bdeloop{k}L$ is complete since only the unit of $L$ is invertible (\lk{lemma.2.3.8}{Lemma\nobreakspace 2.3.8\null }).
Like $H_k$, it has a single cell in each degree less than $k$.
Consequently, the free-attachment adjunction (\lk{definition.2.1.2}{Definition\nobreakspace 2.1.2\null }) gives natural equivalences $\Map_{\Catn{k}}(\rho_k\widetilde D_z,C)\simeq\Map_{\Spa}(E_z,C(c_k))$ for $C\in\{\Bdeloop{k}L,H_k\}$, naturally in $z\in Z_0$.
Passing to sections over $Z_0$, the values $(z,v)\mapsto[\psi(z,v)]$ on $E$ thus define a family $t_z\colon\rho_k\widetilde D_z\to\Bdeloop{k}L$.
The families $h\circ t_z$ and $g|_{D_z}$ agree up to homotopy: under the same identification their values on $E$ are both the composite of $\psi$ with $Q_K([1])\to H_1([1])$, by the choice of lifts to $W$.
Evaluating at the marks $p_{\widetilde D_z}$ now factors $(a^*g)|_{Z_0}$ through $z\mapsto t_z(p_{\widetilde D_z})\in L$.
Since $L$ is discrete and $Z_0$ is connected, this restriction is nullhomotopic.
Thus the component of $f^*$ is missed.
\end{proof}

\begin{example}[The suspended scalar $\Sigma^{n-2}\mathsf b_2$ is not $1$-discrete]
\label{ex:actnec-suspended-scalar}
For $n\geq2$, the walking scalar $\mathsf b_n$ (\lk{example.3.6.3}{Example\nobreakspace 3.6.3\null }) has $\Gen_0(\mathsf b_n)\simeq S^{n-1}$, $\Gen_k(\mathsf b_n)=\varnothing$ for $1\leq k<n$, and $\Gen_n(\mathsf b_n)\simeq\ast$, so $\mathsf b_n$ is $1$-discrete (\lk{definition.2.6.5}{Definition\nobreakspace 2.6.5\null }).
For $n\geq3$, iterating the generator shift of \lk{proposition.4.1.10}{Proposition\nobreakspace 4.1.10\null } (compare \lk{corollary.4.1.13}{Corollary\nobreakspace 4.1.13\null }) gives
\[
  \Gen_{n-2}(\Sigma^{n-2}\mathsf b_2)\simeq\Gen_0(\mathsf b_2)\simeq S^1.
\]
Since $n-2\geq1$, the molecule $\Sigma^{n-2}\mathsf b_2\in\Mol_n$ is not $1$-discrete.
\end{example}

\begin{theorem}[Exact locus of the one-step necklace functor]
\label{thm:actnec-exact-locus}
Let $n\geq0$.
\begin{enumerate}[label=\textup{(\roman*)}]
  \item\ilb{item:actnec-exact-locus-consists-one-discrete-molecules}
  For $P\in\Mol_n$, the following three conditions are equivalent:
  \begin{enumerate}[label=\textup{(\alph*)}]
    \item\ilb{item:actnec-exact-locus-space}
    $(\NecOp F)(P)\to(\Lseg F)(P)$ is an equivalence for every $F\in\PSh(\Mol_n^+)$;
    \item\ilb{item:actnec-exact-locus-set}
    $(\NecOp F)(P)\to(\Lseg F)(P)$ is an equivalence for every $F\in\PSh_{\Set}(\Mol_n^+)$;
    \item\ilb{item:actnec-exact-locus-one-discrete}
    $P$ is $1$-discrete (\lk{definition.2.6.5}{Definition\nobreakspace 2.6.5\null }).
  \end{enumerate}
  \item\ilb{item:actnec-exact-locus-dim-two}
  The natural map $\NecOp\to\Lseg$ on $\PSh(\Mol_n^+)$ is an equivalence if and only if $n\leq2$.
\end{enumerate}
\end{theorem}
\begin{proof}[prf:actnec-exact-locus]
\emph{Assertion~\lk{section*.1117}{\textup{{\textup  {(i)}}\null }}.}
The implication \lk{section*.1118}{\textup{{\textup  {(i)}}\null }\nobreakspace \textup{{\textup  {(a)}}\null }}$\Rightarrow$\lk{section*.1119}{\textup{{\textup  {(i)}}\null }\nobreakspace \textup{{\textup  {(b)}}\null }} is immediate.
The implication \lk{section*.1119}{\textup{{\textup  {(i)}}\null }\nobreakspace \textup{{\textup  {(b)}}\null }}$\Rightarrow$\lk{section*.1120}{\textup{{\textup  {(i)}}\null }\nobreakspace \textup{{\textup  {(c)}}\null }} is the contrapositive of \lk{proposition.8.9.6}{Proposition\nobreakspace 8.9.6\null } (using \lk{section*.321}{Theorem\nobreakspace 3.4.7\null \nobreakspace\textup{{\textup  {(i)}}\null }} for $k\geq n-1$).
For \lk{section*.1120}{\textup{{\textup  {(i)}}\null }\nobreakspace \textup{{\textup  {(c)}}\null }}$\Rightarrow$\lk{section*.1118}{\textup{{\textup  {(i)}}\null }\nobreakspace \textup{{\textup  {(a)}}\null }}, let $P\in\Mol_n$ be $1$-discrete and let $F\in\PSh(\Mol_n^+)$.
By \lk{section*.1106}{Theorem\nobreakspace 8.8.25\null \nobreakspace\textup{{\textup  {(i)}}\null }}, $(\NecOp F)(J_k^nc_k)\xrightarrow{\simeq}(\Lseg F)(J_k^nc_k)$ for every $0\leq k\leq n$.
Hence \lk{section*.1073}{Theorem\nobreakspace 8.7.45\null \nobreakspace\textup{{\textup  {(iii)}}\null }} implies $(\NecOp F)(P)\xrightarrow{\simeq}(\Lseg F)(P)$.

\emph{Assertion~\lk{section*.1121}{\textup{{\textup  {(ii)}}\null }}.}
For $n\leq2$, every $n$-molecule is $1$-discrete (\lk{definition.2.6.5}{Definition\nobreakspace 2.6.5\null }, \lk{section*.321}{Theorem\nobreakspace 3.4.7\null \nobreakspace\textup{{\textup  {(i)}}\null }}), so~\lk{section*.1117}{\textup{{\textup  {(i)}}\null }} implies $\NecOp\xrightarrow{\simeq}\Lseg$.
For $n\geq3$, $\Sigma^{n-2}\mathsf b_2\in\Mol_n$ is not $1$-discrete (\lk{example.8.9.7}{Example\nobreakspace 8.9.7\null }), so~\lk{section*.1117}{\textup{{\textup  {(i)}}\null }} shows that $\NecOp\to\Lseg$ is not an equivalence on $\PSh(\Mol_n^+)$.
\end{proof}

\begin{corollary}[One-step colimits]
\label{cor:actnec-one-step-colimits}
Let $n\geq0$.
For every small diagram $(D_i)_{i\in I}$ in $\Seg(\Theta_n)$ and every $\theta\in\Theta_n$,
\[
  \Bigl(\colim_{i\in I}^{\Seg(\Theta_n)}D_i\Bigr)(\theta)\simeq\Bigl(\NecOp\colim_{i\in I}^{\PSh(\Mol_n^+)}\Ran_{\Theta_n}D_i\Bigr)(\theta).
\]
\end{corollary}
\begin{proof}[prf:actnec-one-step-colimits]
Set $F=\colim_{i\in I}^{\PSh(\Mol_n^+)}\Ran_{\Theta_n}D_i$.
Since $\Ran_{\Theta_n}\colon\Seg(\Theta_n)\xrightarrow{\simeq}\Seg(\Mol_n^+)$ is inverse to $(-)|_{\Theta_n}$ (\lk{corollary.8.8.23}{Corollary\nobreakspace 8.8.23\null }) and $\Lseg$ reflects $\PSh(\Mol_n^+)$ onto $\Seg(\Mol_n^+)$, \lk{section*.1106}{Theorem\nobreakspace 8.8.25\null \nobreakspace\textup{{\textup  {(i)}}\null }} gives
\[
  \colim_{i\in I}^{\Seg(\Theta_n)}D_i
  \simeq\Bigl(\colim_{i\in I}^{\Seg(\Mol_n^+)}\Ran_{\Theta_n}D_i\Bigr)\Big|_{\Theta_n}
  \simeq(\Lseg F)|_{\Theta_n}
  \simeq(\NecOp F)|_{\Theta_n}.\qedhere
\]
\end{proof}

\begin{corollary}[Skeletal Segalification formula for arbitrary molecules]
\label{cor:actnec-skeletal-segalification}
Let $n\geq0$ and let $F\in\PSh(\Mol_n^+)$.
Let $K_F\in\Cpd_n$ be the underlying $n$-computad of $(\NecOp F)|_{\Theta_n}\in\Seg(\Theta_n)\simeq\Alg_{\Tmon{n}}(\Cpd_n)$ (\lk{section*.1106}{Theorem\nobreakspace 8.8.25\null \nobreakspace\textup{{\textup  {(i)}}\null }}, \lk{theorem.5.4.1}{Theorem\nobreakspace 5.4.1\null }).
Then there is an equivalence
\[
  (\Lseg F)(P)\xrightarrow{\ \simeq\ }\Map_{\Cpd_n}\bigl(\Gen(P),K_F\bigr),
\]
natural in $F\in\PSh(\Mol_n^+)$ and $P\in((\Mol_n^+)^{\Inert})^{\op}$.
In particular, for every $P\in\Mol_n^+$, starting with $\Cpd_0=\Spa$ (\lk{definition.2.1.2}{Definition\nobreakspace 2.1.2\null }), the space $(\Lseg F)(P)$ is computed inductively in $n$ pullbacks by \lk{equation.2.1}{Equation\nobreakspace 2.1\null } of \lk{lemma.2.1.3}{Lemma\nobreakspace 2.1.3\null }.
\end{corollary}
\begin{proof}[prf:actnec-skeletal-segalification]
By \lk{construction.7.1.44}{Construction\nobreakspace 7.1.44\null } and \lk{theorem.2.6.2}{Theorem\nobreakspace 2.6.2\null }, realization restricts to a functor $\rho_n\colon(\Mol_n^+)^{\Inert}\to(\Free_n)^{\Inert}\simeq\Cpd_n$.
This gives an equivalence $\rho_n(P)\simeq\Free(\Gen(P))$ natural in $P\in(\Mol_n^+)^{\Inert}$.
By Yoneda and the universal property of the Segalification of $\yo P$ in \lk{corollary.7.4.10}{Corollary\nobreakspace 7.4.10\null }, we obtain, naturally in $F\in\PSh(\Mol_n^+)$ and $P\in((\Mol_n^+)^{\Inert})^{\op}$, the equivalences
\begin{equations*}[rL]
  (\Lseg F)(P)
  &\simeq\Map_{\Seg(\Mol_n^+)}(\Lseg \yo P,\Lseg F)\\
  &\simeq\Map_{\Seg(\Mol_n^+)}\bigl(\rho_n^*\Map_{\Catn{n}}(-,\rho_n(P)),\,\Lseg F\bigr)\\
  &\simeq\Map_{\Seg(\Mol_n^+)}\bigl(\rho_n^*\Map_{\Catn{n}}(-,\Free(\Gen(P))),\,\Lseg F\bigr).
\end{equations*}
By \lk{theorem.8.8.25}{Theorem\nobreakspace 8.8.25\null }\lk{section*.1106}{\textup{{\textup  {(i)}}\null }}--\lk{section*.1107}{\textup{{\textup  {(ii)}}\null }}, $\Lseg F\simeq\Ran_{\Theta_n}((\NecOp F)|_{\Theta_n})$ corresponds under $\Seg(\Mol_n^+)\simeq\Alg_{\Tmon{n}}(\Cpd_n)\simeq\Seg(\Theta_n)$ (\lk{corollary.7.4.8}{Corollary\nobreakspace 7.4.8\null }, \lk{theorem.5.4.1}{Theorem\nobreakspace 5.4.1\null }) to the $\Tmon{n}$-algebra $(\NecOp F)|_{\Theta_n}$, whose underlying computad is $K_F=(\Lseg F)|_{\Atom_n}$.
By the monadic adjunction of \lk{corollary.7.4.8}{Corollary\nobreakspace 7.4.8\null }, whose left adjoint sends $K\in\Cpd_n$ to $\rho_n^*\Map_{\Catn{n}}(-,\Free K)$, the displayed mapping space identifies naturally in $F\in\PSh(\Mol_n^+)$ and $P\in((\Mol_n^+)^{\Inert})^{\op}$ with $\Map_{\Cpd_n}(\Gen(P),K_F)$.
By \lk{equation.2.1}{Equation\nobreakspace 2.1\null } of \lk{lemma.2.1.3}{Lemma\nobreakspace 2.1.3\null }, this computad mapping space is computed inductively in $n$ pullbacks.
\end{proof}

\begin{remark}[Known bounds on iterated necklaces]
\label{rem:actnec-necklace-iterations-known}
By \lk{theorem.8.9.8}{Theorem\nobreakspace 8.9.8\null }, one step of $\NecOp$ suffices for all presheaves if and only if $n\leq2$.
By \lk{theorem.8.3.15}{Theorem\nobreakspace 8.3.15\null }, the sequential colimit $\colim_{m\geq0}\NecOp^m F$ computes $\Lseg F$ in every dimension.
For $n\geq3$, taking the set-valued presheaf $F\in\PSh_{\Set}(\Mol_n^+)$ of \lk{proposition.8.9.6}{Proposition\nobreakspace 8.9.6\null } at $\Sigma^{n-2}\mathsf b_2$ (\lk{example.8.9.7}{Example\nobreakspace 8.9.7\null }), the map $\NecOp F\to\Lseg F$ is not an equivalence, so $\NecOp F\notin\Seg(\Mol_n^+)$ (\lk{proposition.8.3.14}{Proposition\nobreakspace 8.3.14\null }) and hence the second step $\eta_{\NecOp F}\colon\NecOp F\to\NecOp^2 F$ is not an equivalence (\lk{section*.897}{Theorem\nobreakspace 8.3.15\null \nobreakspace\textup{{\textup  {(ii)}}\null }}).
Compare the $n$ ordered one-dimensional Segalifications of \lk{proposition.A.5.5}{Proposition\nobreakspace A.5.5\null } (\cite[{Proposition~2.16}]{BS25}).
\end{remark}

\needspace{6\baselineskip}
\begin{question}[Iterated necklaces]
\label{question:actnec-necklace-iterations}
Let $n\geq3$.
Does there exist an integer $m\geq1$ such that $\NecOp^m F\to\Lseg F$ is an equivalence for every $F\in\PSh(\Mol_n^+)$?
Which presheaves $F\in\PSh(\Mol_n^+)$ satisfy $\NecOp F\simeq\Lseg F$?
\end{question}

\endgroup 
\begingroup 
\nn{}

\chapter{Recognition by supports}\label{chap:suprec-recognition}

A functor $p\colon C\to C'$ out of a free category is cofree if and only if it passes a cellwise test on generators and their boundary spheres (\lk{proposition.9.1.5}{Proposition\nobreakspace 9.1.5\null }).
In particular, this test characterizes the universal free category $\Univ{n}$ (\lk{corollary.9.1.6}{Corollary\nobreakspace 9.1.6\null }).
Iterating the comonad $\Free U_n$ on $\{\bullet\}$ produces a simplicial object $\UChain{n}{\bullet}\colon\Delta^{\op}\to\Free_n$ representing chains of molecules (\lk{proposition.9.2.11}{Proposition\nobreakspace 9.2.11\null }).
Its evaluation at $c_n$ is the simplicial space $\Fun([\bullet],\Mol_n)^{\simeq}$ of chains of $n$-molecules (\lk{corollary.9.2.15}{Corollary\nobreakspace 9.2.15\null }).
In dimension one, $\Univ{1}\simeq\Bdeloop{1}\N$ and $\UChain{1}{1}\simeq\Bdeloop{1}\N^{\ast}$ (\lk{proposition.9.2.18}{Proposition\nobreakspace 9.2.18\null }).
For a simplicial free category $Z_\bullet$ with inert initial-vertex operators, the supports of the iterated faces $d_0$ assemble into a comparison $\sigma_Z\colon\Map(-,Z_\bullet)\to\Mol(-)_\bullet$ (\lk{theorem.9.3.6}{Theorem\nobreakspace 9.3.6\null }).
This comparison lifts to a morphism $\Psi_Z\colon Z_\bullet\to\UChain{n}{\bullet}$ (\lk{corollary.9.3.7}{Corollary\nobreakspace 9.3.7\null }).
The object $\UChain{n}{\bullet}$ is terminal among simplicial free categories with inert initial-vertex operators and degreewise inert morphisms (\lk{corollary.9.3.11}{Corollary\nobreakspace 9.3.11\null }).
By Cofree Recognition (\lk{theorem.9.3.9}{Theorem\nobreakspace 9.3.9\null }), $\sigma_Z$ and $\Psi_Z$ are equivalences if and only if $d_0\colon Z_k\to Z_{k-1}$ is cofree for every $k\geq0$, where $Z_{-1}=\{\bullet\}$.
The Compact Moduli Theorem (\lk{theorem.15.4.2}{Theorem\nobreakspace 15.4.2\null }) applies this criterion to moving arrays.
Terminality also supplies a degreewise inert comparison $\UChain{a}{\bullet}\otimes\UChain{b}{\bullet}\to\UChain{a+b}{\bullet}$ classifying the degreewise Gray product of molecule chains (\lk{corollary.9.3.13}{Corollary\nobreakspace 9.3.13\null }).

This chapter relies on \lk{section.A.3}{Section\nobreakspace A.3\null } of the literature appendix.

\section{Cofree functors and the cell test}\label{sec:suprec-cofree}

\begin{definition}[Cofree functors]
\label{def:suprec-cofree-functor}
Let $n\geq0$.
A functor $p\colon C\to C'$ in $\Catn{n}$ with $C\in\Free_n$ is \emph{cofree} if for every $D\in\Free_n$ postcomposition with $p$ is an equivalence
\[
  p\circ-\colon\Map^{\Inert}(D,C)\xrightarrow{\ \simeq\ }\Map(D,C')
\]
with $\Map^{\Inert}(D,C)$ as in \lk{notation.1.2.12}{Notation\nobreakspace 1.2.12\null }.
\end{definition}

\begin{proposition}[Cofree functors are counits]
\label{prop:suprec-cofree-counit}
Let $n\geq0$, let $p\colon C\to C'$ be a functor in $\Catn{n}$ with $C\in\Free_n$, and let $\kappa\colon\Gen(C)\to U_nC'$ be the computad map adjoint to $p$ under $\Free\dashv U_n$ (\lk{notation.2.6.4}{Notation\nobreakspace 2.6.4\null }, \lk{proposition.2.7.2}{Proposition\nobreakspace 2.7.2\null }).
The following conditions are equivalent:
\begin{enumerate}[label=\textup{(\roman*)}]
  \item\ilb{item:suprec-cofree-counit-functor-condition}
    $p$ is cofree (\lk{definition.9.1.1}{Definition\nobreakspace 9.1.1\null });
  \item\ilb{item:suprec-cofree-counit-generator-comparison-equivalence}
    $\kappa\colon\Gen(C)\to U_nC'$ is an equivalence in $\Cpd_n$;
  \item\ilb{item:suprec-cofree-counit-identification-realization}
    $p$ is equivalent in $(\Catn{n})_{/C'}$ to the counit $\varepsilon_{C'}\colon\Free U_nC'\to C'$.
\end{enumerate}
\end{proposition}
\begin{proof}[prf:suprec-cofree-counit]
Put $X=\Gen(C)$ and identify $C=\Free X$ (\lk{notation.2.6.4}{Notation\nobreakspace 2.6.4\null }).
By $\Free\dashv U_n$ (\lk{proposition.2.7.2}{Proposition\nobreakspace 2.7.2\null }, \lk{notation.2.7.5}{Notation\nobreakspace 2.7.5\null }) and \lk{theorem.2.6.2}{Theorem\nobreakspace 2.6.2\null }, we have $p\simeq\varepsilon_{C'}\circ\Free\kappa$ and, for every $Y\in\Cpd_n$, a commutative square of spaces
\[
  \dg{135}{236.25615pt}{28.11981pt}{29.66002pt}
\]
Since every $D\in\Free_n$ satisfies $D\simeq\Free Y$ for $Y=\Gen(D)$ (\lk{notation.2.6.4}{Notation\nobreakspace 2.6.4\null }), \lk{section*.1125}{\textup{{\textup  {(i)}}\null }} holds if and only if $\kappa_*$ is an equivalence for every $Y\in\Cpd_n$.
By the Yoneda lemma (\cite[{Theorem~8.3.3.13, \href{https://kerodon.net/tag/03NJ}{Tag\nobreakspace 03NJ}}]{Lur18}), this is equivalent to~\lk{section*.1126}{\textup{{\textup  {(ii)}}\null }}.

If $\kappa$ is an equivalence, then $\Free\kappa$ exhibits $p\simeq\varepsilon_{C'}\circ\Free\kappa$ as equivalent over $C'$ to $\varepsilon_{C'}$, proving~\lk{section*.1126}{\textup{{\textup  {(ii)}}\null }}$\Rightarrow$\lk{section*.1127}{\textup{{\textup  {(iii)}}\null }}.
Conversely, let $h\colon C\xrightarrow{\simeq}\Free U_nC'$ be an equivalence over $C'$.
Then $h$ is inert (\lk{section*.84}{Proposition\nobreakspace 1.2.15\null \nobreakspace\textup{{\textup  {(ii)}}\null }}), so $h\simeq\Free\phi$ for an equivalence $\phi\colon X\xrightarrow{\simeq}U_nC'$ in $\Cpd_n$ (\lk{theorem.2.6.2}{Theorem\nobreakspace 2.6.2\null }).
Since $p\simeq\varepsilon_{C'}\circ\Free\phi$, uniqueness of adjoint transposes identifies $\kappa\simeq\phi$, proving~\lk{section*.1127}{\textup{{\textup  {(iii)}}\null }}$\Rightarrow$\lk{section*.1126}{\textup{{\textup  {(ii)}}\null }}.
\end{proof}

\begin{corollary}[Counits are cofree]
\label{cor:suprec-counit-cofree}
For every $n\geq0$ and every $C'\in\Catn{n}$, the counit $\varepsilon_{C'}\colon\Free U_nC'\to C'$ (\lk{notation.2.7.5}{Notation\nobreakspace 2.7.5\null }) is cofree (\lk{definition.9.1.1}{Definition\nobreakspace 9.1.1\null }).
\end{corollary}
\begin{proof}[prf:suprec-counit-cofree]
The counit $\varepsilon_{C'}$ satisfies \lk{section*.1127}{\textup{{\textup  {(iii)}}\null }} of \lk{proposition.9.1.2}{Proposition\nobreakspace 9.1.2\null }, so it is cofree by \lk{section*.1127}{\textup{{\textup  {(iii)}}\null }}$\Rightarrow$\lk{section*.1125}{\textup{{\textup  {(i)}}\null }}.
\end{proof}

\begin{notation}[Cell-test maps]
\label{not:suprec-cell-test-map}
Let \(p\colon C\to C'\) be a functor in \(\Catn{n}\), with \(C\in\Free_n\) and \(0\leq j\leq n\).
Write $\gamma=\gamma_{\Gen(C),j}\colon\Gen_j(C)\to\Map(c_j,C)$ for the $j$-generator map (\lk{definition.2.1.8}{Definition\nobreakspace 2.1.8\null }, \lk{notation.2.6.4}{Notation\nobreakspace 2.6.4\null }) and $\partial\colon\Map(c_j,-)\to\Map(\partial c_j,-)$ for restriction along $\partial c_j\to c_j$ (\lk{notation.1.1.26}{Notation\nobreakspace 1.1.26\null }), with $\partial c_0=\varnothing$.
The \emph{\(j\)-th cell-test map} of \(p\) is
\[
  \operatorname{ct}_j(p)=(p\circ\gamma,\,\partial\gamma)\colon\Gen_j(C)\longrightarrow\Map(c_j,C')\mathop{\times}_{\Map(\partial c_j,C')}\Map(\partial c_j,C),
\]
with the restriction homotopy \(\partial(p\circ\gamma)\simeq p\circ\partial\gamma\) given by naturality of \(\partial\) along \(p\).
\end{notation}

\begin{proposition}[The cell test]
\label{prop:suprec-cell-test}
Let $n\geq0$ and let $p\colon C\to C'$ be a functor in $\Catn{n}$ with $C\in\Free_n$.
Then \(p\) is cofree (\lk{definition.9.1.1}{Definition\nobreakspace 9.1.1\null }) if and only if \(\operatorname{ct}_j(p)\) is an equivalence for every \(0\leq j\leq n\) (\lk{notation.9.1.4}{Notation\nobreakspace 9.1.4\null }).
\end{proposition}
\begin{proof}[prf:suprec-cell-test]
Put $X=\Gen(C)$ so that $C=\Free X$, put $Y=U_nC'$ and $\varepsilon=\varepsilon_{C'}\colon\Free Y\to C'$, and let $\kappa\colon X\to Y$ be adjoint to $p$ (\lk{proposition.2.7.2}{Proposition\nobreakspace 2.7.2\null }), so that $p\simeq\varepsilon\circ\Free\kappa$.
For every $Z\in\Cpd_n$, $\partial c_0=\varnothing$ gives $\Map(\partial c_0,-)\simeq\ast$ and $\gamma_{Z,0}\colon\Gen_0(Z)\xrightarrow{\simeq}\Map(c_0,\Free Z)$ (\lk{definition.2.1.8}{Definition\nobreakspace 2.1.8\null }, \lk{corollary.2.4.1}{Corollary\nobreakspace 2.4.1\null }, \lk{section*.61}{Proposition\nobreakspace 1.1.28\null \nobreakspace\textup{{\textup  {(ii)}}\null }}).
Hence at $j=0$, the map $\operatorname{ct}_j(p)$ identifies with $\Map(c_0,p)\circ\gamma_{X,0}\colon\Gen_0(X)\to\Map(c_0,C')$, which is an equivalence if and only if $\Map(c_0,p)$ is an equivalence.

\emph{Step~1: the counit satisfies the cell test.}
For $j=0$, $\Map(c_0,\varepsilon)\circ\gamma_{Y,0}$ is the adjunction equivalence $\Gen_0(Y)\simeq\Map_{\Cpd_n}(\mathrm{incl}_{0,n}\ast,Y)\xrightarrow{\simeq}\Map(c_0,C')$ (\lk{lemma.2.1.7}{Lemma\nobreakspace 2.1.7\null }, \lk{proposition.2.7.2}{Proposition\nobreakspace 2.7.2\null }), so $\Map(c_0,\varepsilon)$ is an equivalence.
For $1\leq j\leq n$, by \lk{proposition.2.7.2}{Proposition\nobreakspace 2.7.2\null } and \lk{notation.2.7.5}{Notation\nobreakspace 2.7.5\null }, $Y_{\leq j}\simeq U_j(C'_{\leq j})$ satisfies
\[
  \Gen_j(Y)\simeq\Map(c_j,C'_{\leq j})\mathop{\times}_{\Map(\partial c_j,C'_{\leq j})}\Map(\partial c_j,\Free Y_{<j}),
\]
with attaching map $\pr_2$.
Put $D=C'_{\leq j}$, let $i\colon\Free Y_{<j}\to\Free Y_{\leq j}$ be the inclusion of the base of the cell attachment (\lk{definition.2.1.1}{Definition\nobreakspace 2.1.1\null }), and let $c_D\colon\Free Y_{<j}\to D$ be the functor of \lk{construction.2.7.1}{Construction\nobreakspace 2.7.1\null }.
The counit $\varepsilon_D$ corresponds to $\id_{Y_{\leq j}}$ under the adjunction equivalence $\Map_{\Cpd_j}(-,Y_{\leq j})\simeq\Map(\Free(-),D)$ of \lk{proposition.2.7.2}{Proposition\nobreakspace 2.7.2\null }.
Hence $\varepsilon_D\circ i\simeq c_D$ and $\varepsilon_D\circ\gamma_{Y_{\leq j}}\simeq\pr_1$, and the homotopy of the pullback is the composite
\[
  \partial(\varepsilon_D\circ\gamma_{Y_{\leq j}})
  \simeq\varepsilon_D\circ\partial\gamma_{Y_{\leq j}}
  \simeq\varepsilon_D\circ i\circ\pr_2
  \simeq c_D\circ\pr_2
\]
of the naturality homotopy of $\partial$ along $\varepsilon_D$, the attaching square of $Y_{\leq j}$, and $\varepsilon_D\circ i\simeq c_D$.
Under the equivalences $\Map(\partial c_j,\Free Y_{<j})\xrightarrow{\simeq}\Map(\partial c_j,\Free Y)$ and $\Map(T,C'_{\leq j})\xrightarrow{\simeq}\Map(T,C')$ for $T\in\{c_j,\partial c_j\}$ (\lk{corollary.2.4.1}{Corollary\nobreakspace 2.4.1\null }, \lk{lemma.1.1.29}{Lemma\nobreakspace 1.1.29\null }\lk{section*.71}{\textup{{\textup  {(ii)}}\null }}, \lk{section*.72}{\textup{{\textup  {(iii)}}\null }}), the description of $\Gen_j(Y)$ becomes the equivalence
\[
  (\varepsilon\circ\gamma_{Y,j},\,\partial\gamma_{Y,j})\colon\Gen_j(Y)\xrightarrow{\ \simeq\ }\Map(c_j,C')\mathop{\times}_{\Map(\partial c_j,C')}\Map(\partial c_j,\Free Y).
\]

\emph{Step~2: dimension induction on $\kappa$.}
At $j=0$, naturality of $\gamma$ along $\kappa$ gives $\Map(c_0,p)\circ\gamma_{X,0}\simeq\Map(c_0,\varepsilon)\circ\gamma_{Y,0}\circ\Gen_0(\kappa)$.
By Step~1, $\Gen_0(\kappa)$ is an equivalence if and only if $\Map(c_0,p)\circ\gamma_{X,0}$ is an equivalence.
For $1\leq j\leq n$, naturality of $\gamma$ and $\partial$ on $p\simeq\varepsilon\circ\Free\kappa$ yields the commutative square
\[
  \dg{136}{407.87817pt}{33.68791pt}{30.61993pt}
\]
whose right vertical arrow is an equivalence by Step~1.
Since $\partial c_j\in\Catn{j-1}$ (\lk{section*.71}{Lemma\nobreakspace 1.1.29\null \nobreakspace\textup{{\textup  {(ii)}}\null }}), \lk{corollary.2.4.1}{Corollary\nobreakspace 2.4.1\null } and \lk{section*.72}{Lemma\nobreakspace 1.1.29\null \nobreakspace\textup{{\textup  {(iii)}}\null }} identify $(\Free\kappa)_*$ on $\Map(\partial c_j,-)$ with $\Map(\partial c_j,\Free(\kappa_{\leq j-1}))$.
Whenever $\kappa_{\leq j-1}$ is an equivalence, the bottom arrow is therefore an equivalence, so $\Gen_j(\kappa)$ is an equivalence if and only if $\operatorname{ct}_j(p)$ is an equivalence.
By \lk{proposition.9.1.2}{Proposition\nobreakspace 9.1.2\null } and \lk{lemma.2.6.1}{Lemma\nobreakspace 2.6.1\null }, $p$ is cofree if and only if $\Gen_j(\kappa)$ is an equivalence for every $0\leq j\leq n$, equivalently $\kappa_{\leq j}$ is an equivalence for every $0\leq j\leq n$.
Induction on $j=0,\ldots,n$ concludes the proof.
\end{proof}

\begin{corollary}[Recognizing the universal free category]
\label{cor:suprec-universal-free}
Let $n\geq0$ and let $C\in\Free_n$.
Then $C$ is equivalent to $\Univ{n}$ in $\Catn{n}$ if and only if $\Gen_0(C)\simeq\ast$ and
\[
  \partial\gamma\colon\Gen_j(C)\longrightarrow\Map(\partial c_j,C)
\]
is an equivalence of spaces for every $1\leq j\leq n$.
\end{corollary}
\begin{proof}[prf:suprec-universal-free]
Let $p\colon C\to\{\bullet\}$ be the unique functor to the terminal category (\lk{notation.1.1.2}{Notation\nobreakspace 1.1.2\null }).
Because $\{\bullet\}$ is terminal in $\Catn{n}$, $C\simeq\Univ{n}$ in $\Catn{n}$ if and only if $p$ is equivalent to $\varepsilon_{\{\bullet\}}\colon\Univ{n}\to\{\bullet\}$ in $(\Catn{n})_{/\{\bullet\}}$, if and only if $p$ is cofree (\lk{proposition.9.1.2}{Proposition\nobreakspace 9.1.2\null }).
For every $0\leq j\leq n$, we have $\Map(c_j,\{\bullet\})\simeq\ast$ and $\Map(\partial c_j,\{\bullet\})\simeq\ast$, while $\Map(\partial c_0,C)\simeq\ast$.
Applying \lk{proposition.9.1.5}{Proposition\nobreakspace 9.1.5\null } to $p$ yields the stated equivalence.
\end{proof}

\section{First-support recognition and universal chains}\label{sec:suprec-universal}

The supports of the iterated faces $d_0$ define maps $\theta_k\colon\Map(-,Z_k)\to\Mol(-)_k$.
The first-support criterion (\lk{proposition.9.2.9}{Proposition\nobreakspace 9.2.9\null }) characterizes when these maps are equivalences.
Applied to the counit tower, it constructs the universal chain object $\UChain{n}{\bullet}$ (\lk{proposition.9.2.11}{Proposition\nobreakspace 9.2.11\null }).

\begin{notation}[Yoneda embedding and the molecular chain presheaf]
\label{not:suprec-chain-presheaf}
Let $n\geq0$.
Write $\yo_{\Free_n}\colon\Free_n\hookrightarrow\Fun(\Free_n^{\op},\Spa)$ for the Yoneda embedding of $\Free_n$ (\cite[{Theorem~8.3.3.13, \href{https://kerodon.net/tag/03NJ}{Tag\nobreakspace 03NJ}}]{Lur18}).
Write
\[
  \Mol(-)_\bullet\colon\Delta^{\op}\longrightarrow\Fun(\Free_n^{\op},\Spa),
  \qquad [k]\longmapsto\Fun\bigl([k],\Mol(-)\bigr)^{\simeq},
\]
for the simplicial presheaf obtained by postcomposing $\Mol\colon\Free_n^{\op}\to\CatInf$ (\lk{definition.3.1.4}{Definition\nobreakspace 3.1.4\null }, \lk{corollary.3.1.17}{Corollary\nobreakspace 3.1.17\null }) with $[k]\mapsto\Fun([k],-)^{\simeq}$.
\end{notation}

\begin{lemma}[Pointwise representable diagrams]
\label{lem:suprec-pointwise-representable}
Let $m\geq0$ and let $K$ be an $\infty$-category.
In the shifted universe pair $(\mathcal U_1,\mathcal U_2)$ (\lk{convention.1.1.1}{Convention\nobreakspace 1.1.1\null }, \lk{notation.9.2.1}{Notation\nobreakspace 9.2.1\null }), postcomposition with the Yoneda embedding $\yo_{\Free_m}\colon\Free_m\hookrightarrow\Fun(\Free_m^{\op},\Spa)$ defines a fully faithful functor
\[
  (\yo_{\Free_m})_*\colon\Fun(K,\Free_m)\longrightarrow\Fun\bigl(K,\Fun(\Free_m^{\op},\Spa)\bigr)
\]
whose essential image consists of those functors $F\colon K\to\Fun(\Free_m^{\op},\Spa)$ such that $F(x)$ is representable for every $x\in K$.
\end{lemma}
\begin{proof}[prf:suprec-pointwise-representable]
By the Yoneda lemma (\cite[{Theorem~8.3.3.13, \href{https://kerodon.net/tag/03NJ}{Tag\nobreakspace 03NJ}}]{Lur18}), $\yo_{\Free_m}$ factors as an equivalence $\Free_m\xrightarrow{\simeq}\mathrm{Rep}\hookrightarrow\Fun(\Free_m^{\op},\Spa)$ onto the full subcategory of representable presheaves.
For each full subcategory $\cD\hookrightarrow\cE$, postcomposition $\Fun(K,\cD)\hookrightarrow\Fun(K,\cE)$ is the inclusion of the full subcategory spanned by the functors landing objectwise in $\cD$ (\cite[{Definition~4.1.2.17, \href{https://kerodon.net/tag/01CW}{Tag\nobreakspace 01CW}}]{Lur18} and \cite[{Remark~4.1.2.18, \href{https://kerodon.net/tag/01CX}{Tag\nobreakspace 01CX}}]{Lur18}).
Applying this to $\mathrm{Rep}\hookrightarrow\Fun(\Free_m^{\op},\Spa)$ and transporting along $\Free_m\xrightarrow{\simeq}\mathrm{Rep}$ proves both full faithfulness of $(\yo_{\Free_m})_*$ and the characterization of its essential image.
\end{proof}

\begin{definition}[$d_0$-towers]
\label{def:suprec-d0-tower}
Let $n\geq0$.
A \emph{$d_0$-tower} is a sequence of functors in $\Catn{n}$
\[
  \cdots\xrightarrow{\ d_0\ }Z_2\xrightarrow{\ d_0\ }Z_1\xrightarrow{\ d_0\ }Z_0\xrightarrow{\ d_0\ }Z_{-1}=\{\bullet\}
\]
with $Z_k\in\Free_n$ for every $k\geq0$.
\end{definition}

\begin{lemma}[Chains starting at the identity]
\label{lem:suprec-initial-chains}
Let \(D\in\Free_n\) and \(k\geq1\). The molecule \((D,\id_D)\) is initial in \(\Mol(D)\) (\lk{definition.3.1.1}{Definition\nobreakspace 3.1.1\null }). Restriction along \(\delta^0\colon[k-1]\hookrightarrow[k]\), \(i\mapsto i+1\), is an equivalence from the subspace of \(\Mol(D)_k\) on chains with initial vertex \((D,\id_D)\) to \(\Mol(D)_{k-1}\).
\end{lemma}
\begin{proof}[prf:suprec-initial-chains]
For every $D\in\Free_n$ and every $(E,a)\in\Mol(D)=(\Free_n)^{\Act}_{D/}$, we have $\Map_{\Mol(D)}((D,\id_D),(E,a))\simeq\fib_a(\id_D^*)\simeq\ast$ (\cite[{Corollary~4.6.8.18, \href{https://kerodon.net/tag/02R3}{Tag\nobreakspace 02R3}}]{Lur18}).
Hence $\id_D$ is initial in $\Mol(D)$ (\cite[{Definition~4.7.3.1, \href{https://kerodon.net/tag/02H7}{Tag\nobreakspace 02H7}}]{Lur18}, \cite[{Corollary~4.7.3.12, \href{https://kerodon.net/tag/06R2}{Tag\nobreakspace 06R2}}]{Lur18}).
Let $k\geq1$.
Since $\{i\in[k-1]:\delta^0(i)\leq0\}=\varnothing$, a functor $[k]\to\Mol(D)$ is a left Kan extension along $\delta^0\colon[k-1]\hookrightarrow[k]$ if and only if its value at $0$ is initial in $\Mol(D)$, and restriction along $\delta^0$ from such functors to $\Fun([k-1],\Mol(D))$ is an equivalence of $\infty$-categories (\cite[{Corollary~7.3.6.15, \href{https://kerodon.net/tag/030S}{Tag\nobreakspace 030S}}]{Lur18}).
In particular, restriction along $\delta^0$ induces an equivalence on maximal subgroupoids.
\end{proof}

\begin{construction}[Support chains of a tower]
\label{con:suprec-support-chains}
Let $n\geq0$, and let $(Z_k,d_0)$ be a $d_0$-tower (\lk{definition.9.2.3}{Definition\nobreakspace 9.2.3\null }).
Set $u_0=(Z_0,\id_{Z_0})\in\Mol(Z_0)_0$, and recursively for $k\geq1$ define $u_k\in\Mol(Z_k)_k=\Fun([k],\Mol(Z_k))^{\simeq}$ (\lk{definition.3.1.1}{Definition\nobreakspace 3.1.1\null }, \lk{notation.9.2.1}{Notation\nobreakspace 9.2.1\null }) to be the chain with \(u_k(0)\simeq(Z_k,\id_{Z_k})\) and \((\delta^0)^*u_k\simeq d_0^!u_{k-1}\), unique up to contractible choice by \lk{lemma.9.2.4}{Lemma\nobreakspace 9.2.4\null }.
For every $k\geq0$ and $D\in\Free_n$, define the \emph{support-chain map}
\[
  \theta_{k,D}\colon\Map(D,Z_k)\longrightarrow\Mol(D)_k,
  \qquad f\longmapsto f^!u_k.
\]
Write $\theta_k=(\theta_{k,D})_{D\in\Free_n}$ for this family of maps.
\end{construction}

\begin{proposition}[Naturality and vertices of support chains]
\label{prop:suprec-support-chains}
Let $n\geq0$, and let $(Z_k,d_0)$ be a $d_0$-tower (\lk{definition.9.2.3}{Definition\nobreakspace 9.2.3\null }) with the support chains $u_k$ and maps $\theta_{k,D}$ of \lk{construction.9.2.5}{Construction\nobreakspace 9.2.5\null }.
\begin{enumerate}[label=\textup{(\roman*)}]
  \item\ilb{item:suprec-support-chains-naturality-chain-comparison}
    For every $k\geq0$, the maps $\theta_{k,D}$ are natural in $D\in\Free_n^{\op}$ and define a natural transformation of presheaves
    \[
      \theta_k\colon\Map(-,Z_k)\longrightarrow\Mol(-)_k.
    \]
    For every $k\geq1$, they satisfy $(\delta^0)^*\circ\theta_k\simeq\theta_{k-1}\circ(d_0\circ-)$.
  \item\ilb{item:suprec-support-chains-vertices}
    For every $k\geq0$, every $D\in\Free_n$, every $f\colon D\to Z_k$, and every $0\leq i\leq k$, the $i$-th vertex of $\theta_{k,D}(f)$ is $(\Supp(d_0^i\circ f),s_{d_0^i\circ f})$; that is, $\theta_{k,D}(f)$ is the chain of supports of $f,d_0f,\ldots,d_0^kf$.
\end{enumerate}
\end{proposition}
\begin{proof}[prf:suprec-support-chains]
In the shifted universe pair $(\mathcal U_1,\mathcal U_2)$ of \lk{convention.1.1.1}{Convention\nobreakspace 1.1.1\null }, the Yoneda lemma (\cite[{Proposition~8.3.1.3, \href{https://kerodon.net/tag/03M5}{Tag\nobreakspace 03M5}}]{Lur18}, \cite[{Proposition~8.4.2.5, \href{https://kerodon.net/tag/03W6}{Tag\nobreakspace 03W6}}]{Lur18}) applied to $\Mol(-)_k\in\Fun(\Free_n^{\op},\Spa)$ associates to $u_k$ the natural transformation $\theta_k\colon\Map(-,Z_k)\to\Mol(-)_k$, $f\mapsto f^!u_k$.
For every $k\geq1$, both $(\delta^0)^*\circ\theta_k$ and $\theta_{k-1}\circ(d_0\circ-)$ evaluate at $\id_{Z_k}$ to $(\delta^0)^*u_k\simeq d_0^!u_{k-1}=\theta_{k-1,Z_k}(d_0)$, hence agree by the Yoneda lemma.
This proves~\lk{section*.1134}{\textup{{\textup  {(i)}}\null }}.

Induction on \(k\) using \lk{construction.9.2.5}{Construction\nobreakspace 9.2.5\null }, \lk{lemma.3.1.5}{Lemma\nobreakspace 3.1.5\null } and \lk{section*.102}{Lemma\nobreakspace 1.3.5\null \nobreakspace\textup{{\textup  {(ii)}}\null }} gives \(u_k(i)\simeq(\Supp(d_0^i),s_{d_0^i})\) for \(0\leq i\leq k\).
For every $k\geq0$, every $D\in\Free_n$, every $f\colon D\to Z_k$, and every $0\leq i\leq k$, \lk{lemma.3.1.5}{Lemma\nobreakspace 3.1.5\null } and \lk{section*.102}{Lemma\nobreakspace 1.3.5\null \nobreakspace\textup{{\textup  {(ii)}}\null }} give
\[
  \bigl(\theta_{k,D}(f)\bigr)(i)\simeq f^!\bigl(u_k(i)\bigr)\simeq\bigl(\Supp(d_0^i\circ f),s_{d_0^i\circ f}\bigr),
\]
proving~\lk{section*.1135}{\textup{{\textup  {(ii)}}\null }}.
\end{proof}

\begin{construction}[The active-factor functor]
\label{con:suprec-active-factor-functor}
Let $n\geq0$.
For the full subcategory $\Fun'([2],\Free_n)\subseteq\Fun([2],\Free_n)$ spanned by $2$-simplices $X\actto Y\inertto Z$ (\lk{notation.3.1.2}{Notation\nobreakspace 3.1.2\null }), write $d_1=(d^1)^*\colon\Fun'([2],\Free_n)\to\Fun([1],\Free_n)$ for composition omitting vertex~$1$ and $d_2=(d^2)^*\colon\Fun'([2],\Free_n)\to\cA_n$ for the active-factor projection omitting vertex~$2$.
Choose an inverse $s\colon\Fun([1],\Free_n)\xrightarrow{\simeq}\Fun'([2],\Free_n)$ of the equivalence $d_1$ over $\Free_n\times\Free_n$ (\lk{section*.88}{Proposition\nobreakspace 1.2.15\null \nobreakspace\textup{{\textup  {(vi)}}\null }}, \lk{corollary.2.6.8}{Corollary\nobreakspace 2.6.8\null }, \lk{proposition.1.2.5}{Proposition\nobreakspace 1.2.5\null }), unique up to contractible choice, and set
\[
  S:=d_2\circ s\colon\Fun([1],\Free_n)\longrightarrow\cA_n
  \qquad\textnormal{(\lk{notation.3.1.2}{Notation\nobreakspace 3.1.2\null })}.
\]
The inverse $s$ over $\Free_n\times\Free_n$ supplies the coherent identification $\ev_0\circ S\simeq\ev_0$.
\end{construction}

\begin{lemma}[Inert targets give cartesian active factors]
\label{lem:suprec-active-factor-cartesian}
Let $n\geq0$, with $S\colon\Fun([1],\Free_n)\to\cA_n$ as in \lk{construction.9.2.7}{Construction\nobreakspace 9.2.7\null }.
For every morphism $(g,r)\colon(f\colon X\to Y)\to(f'\colon X'\to Y')$ in $\Fun([1],\Free_n)$ whose target leg $r\colon Y\inertto Y'$ is inert, the morphism $S(g,r)$ is an $\ev_0$-cartesian morphism of $\cA_n$ (\lk{lemma.3.1.3}{Lemma\nobreakspace 3.1.3\null }).
\end{lemma}
\begin{proof}[prf:suprec-active-factor-cartesian]
Applying the factorization inverse $s$ of \lk{construction.9.2.7}{Construction\nobreakspace 9.2.7\null } to $(g,r)$ yields a commutative diagram in $\Free_n$,
\[
  \dg{137}{135.1871pt}{27.24344pt}{27.57678pt}
\]
Because $m_1\circ u\simeq r\circ m_0\in\Inert$, right cancellation yields $u\in\Inert$ (\lk{proposition.1.2.15}{Proposition\nobreakspace 1.2.15\null }\lk{section*.84}{\textup{{\textup  {(ii)}}\null }}, \lk{section*.86}{\textup{{\textup  {(iv)}}\null }}).
Thus the left square $S(g,r)$ is $\ev_0$-cartesian in $\cA_n$ by \lk{lemma.3.1.3}{Lemma\nobreakspace 3.1.3\null }.
\end{proof}

\begin{proposition}[First-support recognition]
\label{prop:suprec-first-support}
Let $n\geq0$, let $(Z_k,d_0)$ be a $d_0$-tower (\lk{definition.9.2.3}{Definition\nobreakspace 9.2.3\null }), and let $k\geq0$.
The maps $\theta_{i,D}\colon\Map(D,Z_i)\to\Mol(D)_i$ of \lk{construction.9.2.5}{Construction\nobreakspace 9.2.5\null } are equivalences for every $0\leq i\leq k$ and every $D\in\Free_n$ if and only if $d_0\colon Z_i\to Z_{i-1}$ is cofree (\lk{definition.9.1.1}{Definition\nobreakspace 9.1.1\null }) for every $0\leq i\leq k$.
\end{proposition}
\begin{proof}[prf:suprec-first-support]
\emph{Step~1: degree zero and first-support fibres.}
Fix $i\geq0$.
Restricting $S$ of \lk{construction.9.2.7}{Construction\nobreakspace 9.2.7\null } to the fibre $(\Free_n)_{/Z_i}$ of $\ev_1$ gives a morphism of cartesian fibrations $(\Free_n)_{/Z_i}\to\cA_n$ over $\Free_n$ by \lk{lemma.9.2.8}{Lemma\nobreakspace 9.2.8\null } with $r=\id_{Z_i}$ and \lk{lemma.3.1.3}{Lemma\nobreakspace 3.1.3\null }.
Straightening (\cite[{Theorem~3.2.0.1}]{Lur09}) yields a natural transformation $\Map(-,Z_i)\to\Mol(-)^{\simeq}$ whose component at each $D\in\Free_n$ is the active-factor projection of \lk{lemma.3.1.15}{Lemma\nobreakspace 3.1.15\null },
\[
  \Map(D,Z_i)\simeq\Fact_{\Free_n}(D,Z_i)\longrightarrow\Mol(D)^{\simeq}.
\]
Both this projection and $\ev_0\circ\theta_i\colon\Map(-,Z_i)\to\Mol(-)^{\simeq}$ send $\id_{Z_i}$ to $(Z_i,\id_{Z_i})\in\Mol(Z_i)^{\simeq}$ (\lk{construction.9.2.5}{Construction\nobreakspace 9.2.5\null }, \lk{section*.1134}{Proposition\nobreakspace 9.2.6\null \nobreakspace\textup{{\textup  {(i)}}\null }}, \lk{lemma.3.1.5}{Lemma\nobreakspace 3.1.5\null }), so they agree by the Yoneda lemma (\cite[{Proposition~8.3.1.3, \href{https://kerodon.net/tag/03M5}{Tag\nobreakspace 03M5}}]{Lur18}, \cite[{Proposition~8.4.2.5, \href{https://kerodon.net/tag/03W6}{Tag\nobreakspace 03W6}}]{Lur18}).
Hence for every $D\in\Free_n$ and every $(E,a)\in\Mol(D)^{\simeq}$, the fibre of $\ev_0\circ\theta_{i,D}$ over $(E,a)$ is $\Map^{\Inert}(E,Z_i)$, with its map to $\Map(D,Z_i)$ given by $a^*\colon m\mapsto m\circ a$ (\lk{lemma.3.1.15}{Lemma\nobreakspace 3.1.15\null }).
At $i=0$, we have $\ev_0\circ\theta_0=\theta_0$ and $Z_{-1}=\{\bullet\}$.
Thus $\theta_{0,D}$ is an equivalence for every $D\in\Free_n$ if and only if $\Map^{\Inert}(E,Z_0)\simeq\ast$ for every $E\in\Free_n$ (\lk{lemma.1.1.5}{Lemma\nobreakspace 1.1.5\null }; for necessity, test at $(D,\id_D)$), which is cofreeness of $d_0\colon Z_0\to\{\bullet\}$.

\emph{Step~2: fibre identification in positive degree.}
Fix $i\geq1$, $D\in\Free_n$, and $(E,a)\in\Mol(D)^{\simeq}$.
By Step~1, the fibre of $\ev_0\circ\theta_{i,D}$ over $(E,a)$ is $\Map^{\Inert}(E,Z_i)$ via $a^*$.
For every $\infty$-category $\cC$ and every $x\in\cC$, writing $[i]=[0]\star[i-1]$, the universal property of the undercategory $\cC_{x/}$ (\cite[{Theorem~4.6.2.8, \href{https://kerodon.net/tag/01HV}{Tag\nobreakspace 01HV}}]{Lur18}, \cite[{Theorem~4.6.4.19, \href{https://kerodon.net/tag/01KU}{Tag\nobreakspace 01KU}}]{Lur18}) identifies $\{x\}\times_{\cC^{\simeq}}\Fun([i],\cC)^{\simeq}$ naturally in $(\cC,x)$ with $\Fun([i-1],\cC_{x/})^{\simeq}$, turning $(\delta^0)^*$ into postcomposition with the undercategory forgetful functor $\cC_{x/}\to\cC$ forgetting the cone vertex $x$.
By \lk{lemma.3.2.1}{Lemma\nobreakspace 3.2.1\null } and \lk{lemma.3.2.2}{Lemma\nobreakspace 3.2.2\null } applied to $a\colon D\actto E$ and $(E,\id_E)\in\Mol(E)$, the base-forgetting functors $\operatorname{forg}_{\id_E}\colon\Mol(E)_{\id_E/}\xrightarrow{\simeq}\Mol(E)$ and $\operatorname{forg}_a\colon\Mol(D)_{a/}\xrightarrow{\simeq}\Mol(E)$ are equivalences satisfying $\operatorname{forg}_a\circ a^!_{\id_E/}\simeq\operatorname{forg}_{\id_E}$.
By two-out-of-three, $a^!_{\id_E/}\colon\Mol(E)_{\id_E/}\xrightarrow{\simeq}\Mol(D)_{a/}$ is an equivalence.
Moreover, because $\id_E$ is initial in $\Mol(E)$ (\cite[{Definition~4.7.3.1, \href{https://kerodon.net/tag/02H7}{Tag\nobreakspace 02H7}}]{Lur18}, \cite[{Corollary~4.7.3.12, \href{https://kerodon.net/tag/06R2}{Tag\nobreakspace 06R2}}]{Lur18}), the undercategory forgetful functor $\Mol(E)_{\id_E/}\to\Mol(E)$ forgetting the cone vertex $\id_E$ is an equivalence, and is naturally equivalent to $\operatorname{forg}_{\id_E}$ via $h\circ\id_E\simeq h$.
Applying $\Fun([i-1],-)^{\simeq}$ to $a^!_{\id_E/}$ and to this undercategory forgetful functor therefore yields the two equivalences
\begin{equations*}[rL]
  a^!&\colon\{\id_E\}\mathop{\times}_{\Mol(E)^{\simeq}}\Mol(E)_i\xrightarrow{\ \simeq\ }\{a\}\mathop{\times}_{\Mol(D)^{\simeq}}\Mol(D)_i,\\
  (\delta^0)^*&\colon\{\id_E\}\mathop{\times}_{\Mol(E)^{\simeq}}\Mol(E)_i\xrightarrow{\ \simeq\ }\Mol(E)_{i-1}.
\end{equations*}
Naturality of $\ev_0\circ\theta_i$ along $a\colon D\actto E$ gives a map from the fibre of $\ev_0\circ\theta_{i,E}$ over $(E,\id_E)$ to the fibre of $\ev_0\circ\theta_{i,D}$ over $(E,a)$ induced by $a^*\colon\Map(E,Z_i)\to\Map(D,Z_i)$.
We show that this map is the identity of $\Map^{\Inert}(E,Z_i)$ under the identifications of Step~1.
Let $m\colon E\inertto Z_i$ be inert, so that $s(m)\simeq(\id_E,m)$ for the factorization inverse $s$ of \lk{construction.9.2.7}{Construction\nobreakspace 9.2.7\null }, and write $s(m\circ a)=(b,v)$.
Applying $s$ to $(a,\id_{Z_i})\colon m\circ a\to m$ gives, naturally in $m$, a middle arrow $u$ with $u\circ b\simeq a$ and $m\circ u\simeq v$.
By cancellation $u$ is active and inert, hence an equivalence (\lk{proposition.1.2.15}{Proposition\nobreakspace 1.2.15\null }).
The square $S(a,\id_{Z_i})$ with target leg $u$ is the cartesian lift that computes the naturality of the active-factor projection (\lk{lemma.9.2.8}{Lemma\nobreakspace 9.2.8\null }).
Hence the map of fibres sends $(\id_E,m)$ to $(b,v)$, which $u$ identifies with $(a,m)$.

Naturality of $\theta_i$ along $a\colon D\actto E$ over $\ev_0\circ\theta_i$ and the identity $(\delta^0)^*\circ\theta_{i,E}\simeq\theta_{i-1,E}\circ(d_0\circ-)$ (\lk{section*.1134}{Proposition\nobreakspace 9.2.6\null \nobreakspace\textup{{\textup  {(i)}}\null }}) yield the commutative diagram of spaces
\[
  \dg{138}{263.98969pt}{45.92345pt}{45.92345pt}
\]
whose left vertical composite is $\theta_{i-1,E}\circ(d_0\circ-)\colon\Map^{\Inert}(E,Z_i)\to\Map(E,Z_{i-1})\to\Mol(E)_{i-1}$.

\emph{Step~3: induction.}
Suppose that $d_0\colon Z_i\to Z_{i-1}$ is cofree for every $0\leq i\leq k$.
Induction on $i$ using Steps~1 and~2 shows that $\theta_{i,D}$ induces an equivalence on the fibres over every point of $\Mol(D)^{\simeq}$.
For each $w\in\Mol(D)_i$, the fibre of $\theta_{i,D}$ over $w$ is the fibre over $w$ of the induced equivalence over $w(0)$.
This fibre is contractible, so $\theta_{i,D}$ is an equivalence by \lk{lemma.1.1.5}{Lemma\nobreakspace 1.1.5\null }.
Conversely, suppose that $\theta_{i,D}$ is an equivalence for every $0\leq i\leq k$ and every $D\in\Free_n$.
Then $d_0\colon Z_0\to\{\bullet\}$ is cofree by Step~1.
For every $1\leq i\leq k$ and every $D\in\Free_n$, Step~2 at $(E,a)=(D,\id_D)$ makes $\theta_{i-1,D}\circ(d_0\circ-)$ an equivalence, so $d_0\circ-$ is an equivalence by two-out-of-three and $d_0\colon Z_i\to Z_{i-1}$ is cofree.
\end{proof}

\begin{construction}[The universal chain tower]
\label{con:suprec-universal-chain-tower}
Let $n\geq0$.
For every $k\geq0$, set $\UChain{n}{k}=(\Free U_n)^{k+1}(\{\bullet\})\in\Free_n$ (\lk{proposition.2.7.2}{Proposition\nobreakspace 2.7.2\null }, \lk{notation.2.7.5}{Notation\nobreakspace 2.7.5\null }), and set $\UChain{n}{-1}=\{\bullet\}$.
The \emph{universal chain tower} is the $d_0$-tower (\lk{definition.9.2.3}{Definition\nobreakspace 9.2.3\null })
\[
  \cdots\xrightarrow{\ \varepsilon\ }\UChain{n}{2}\xrightarrow{\ \varepsilon\ }\UChain{n}{1}\xrightarrow{\ \varepsilon\ }\UChain{n}{0}\xrightarrow{\ \varepsilon\ }\{\bullet\}
\]
whose maps $d_0\colon\UChain{n}{k}\to\UChain{n}{k-1}$ are the counits $\varepsilon$ of $\Free\dashv U_n$ (\lk{notation.2.7.5}{Notation\nobreakspace 2.7.5\null }).
\end{construction}

\begin{proposition}[The universal chain object]
\label{prop:suprec-uchain-representability}
Let $n\geq0$, and consider the universal chain tower $(\UChain{n}{k},\varepsilon)$ of \lk{construction.9.2.10}{Construction\nobreakspace 9.2.10\null }.
\begin{enumerate}[label=\textup{(\roman*)}]
  \item\ilb{item:suprec-uchain-representability-molecular-chains}
    For every $k\geq0$, the map $\theta_k\colon\Map(-,\UChain{n}{k})\to\Mol(-)_k$ of \lk{construction.9.2.5}{Construction\nobreakspace 9.2.5\null } (\lk{notation.9.2.1}{Notation\nobreakspace 9.2.1\null }) is an equivalence of presheaves on $\Free_n$.
    Moreover, the objects $\UChain{n}{k}$ carry a simplicial structure $\UChain{n}{\bullet}\colon\Delta^{\op}\to\Free_n$, unique up to contractible choice, making these equivalences natural in $[k]\in\Delta^{\op}$ as an equivalence of simplicial presheaves
    \[
      \theta\colon\Map(-,\UChain{n}{\bullet})\xrightarrow{\ \simeq\ }\Mol(-)_\bullet .
    \]
  \item\ilb{item:suprec-uchain-representability-first-face-counit}
    Augment $\UChain{n}{\bullet}$ by the unique functor $d_0\colon\UChain{n}{0}\to\UChain{n}{-1}=\{\bullet\}$.
    For every $k\geq0$, the face $d_0\colon\UChain{n}{k}\to\UChain{n}{k-1}$ is equivalent to the counit $\varepsilon_{\UChain{n}{k-1}}$.
\end{enumerate}
\end{proposition}
\begin{proof}[prf:suprec-uchain-representability]
Put $C_k=\UChain{n}{k}\in\Free_n$ for every $k\geq0$; in particular, $C_0=\Univ{n}$.
Every map in the counit tower is cofree (\lk{corollary.9.1.3}{Corollary\nobreakspace 9.1.3\null }), so by \lk{proposition.9.2.9}{Proposition\nobreakspace 9.2.9\null } the map $\theta_k\colon\Map(-,C_k)\to\Mol(-)_k$ is an equivalence for every $k\geq0$.
In the shifted universe pair $(\mathcal U_1,\mathcal U_2)$ (\lk{convention.1.1.1}{Convention\nobreakspace 1.1.1\null }, \lk{notation.9.2.1}{Notation\nobreakspace 9.2.1\null }), $\yo_{\Free_n}\colon\Free_n\hookrightarrow\Fun(\Free_n^{\op},\Spa)$ is fully faithful.
By \lk{lemma.9.2.2}{Lemma\nobreakspace 9.2.2\null } with $K=\Delta^{\op}$, $(\yo_{\Free_n})_*$ is fully faithful and $\Mol(-)_\bullet$ lies in its essential image.
Thus $\Mol(-)_\bullet$ lifts, uniquely up to contractible choice, to a simplicial object $\UChain{n}{\bullet}\colon\Delta^{\op}\to\Free_n$ with natural equivalence $\theta$, proving~\lk{section*.1139}{\textup{{\textup  {(i)}}\null }}.

For~\lk{section*.1140}{\textup{{\textup  {(ii)}}\null }}, when $k=0$ we have $d_0\simeq\varepsilon$ because $\{\bullet\}$ is terminal in $\Catn{n}$.
For $k\geq1$, simplicial naturality of $\theta$ along $\delta^0\colon[k-1]\to[k]$ evaluated at $\id_{C_k}$ gives $\theta_{k-1}(d_0)\simeq(\delta^0)^*u_k\simeq\varepsilon^!u_{k-1}=\theta_{k-1}(\varepsilon)$ (\lk{construction.9.2.5}{Construction\nobreakspace 9.2.5\null }).
Since $\theta_{k-1}$ is an equivalence, $d_0\simeq\varepsilon$.
\end{proof}

\begin{definition}[Inert initial-vertex operators]
\label{def:suprec-inert-initial-vertex}
For each $k\geq0$, write $e_0\colon[0]\to[k]$ for the morphism sending $0\mapsto0$.
Let $n\geq0$.
A simplicial object $Z_\bullet\colon\Delta^{\op}\to\Free_n$ has \emph{inert initial-vertex operators} if $Z(\alpha^{\op})\colon Z_k\to Z_l$ is inert (\lk{definition.1.2.11}{Definition\nobreakspace 1.2.11\null }) for every morphism $\alpha\colon[l]\to[k]$ in $\Delta$ with $\alpha(0)=0$.
Write
\[
  \Fun^{\Inert}_0(\Delta^{\op},\Free_n)\subseteq\Fun(\Delta^{\op},\Free_n)
\]
for the subcategory whose objects are the simplicial objects with inert initial-vertex operators and whose morphisms are the degreewise inert natural transformations.
\end{definition}

\begin{definition}[Families of simplicial free categories]
\label{def:suprec-p-family}
Let $n\geq0$ and let $P$ be a large $\infty$-category (\lk{convention.1.1.1}{Convention\nobreakspace 1.1.1\null }).
A \emph{$P$-family in $\Fun^{\Inert}_0(\Delta^{\op},\Free_n)$} is a functor $Z\colon P\times\Delta^{\op}\to\Free_n$ whose adjoint factors through $\Fun^{\Inert}_0(\Delta^{\op},\Free_n)$ (\lk{definition.9.2.12}{Definition\nobreakspace 9.2.12\null }).
Thus $Z(\varphi,\id_{[k]})$ is inert for every morphism $\varphi$ of $P$ and every $k\geq0$, and $Z(\id_x,\alpha^{\op})$ is inert for every $x\in P$ and every $\alpha\colon[l]\to[k]$ with $\alpha(0)=0$.
\end{definition}

\begin{lemma}[Initial-vertex operators of $\UChain{n}{\bullet}$ are inert]
\label{lem:suprec-uchain-initial-vertex}
Let $n\geq0$.
For every $k\geq0$, the first-vertex operator $e_0^*\colon\UChain{n}{k}\to\Univ{n}$ of $\UChain{n}{\bullet}$ (\lk{definition.9.2.12}{Definition\nobreakspace 9.2.12\null }, \lk{section*.1139}{Proposition\nobreakspace 9.2.11\null \nobreakspace\textup{{\textup  {(i)}}\null }}) is equivalent to the inert structure functor $\operatorname{str}_{\UChain{n}{k}}$ of \lk{notation.3.1.13}{Notation\nobreakspace 3.1.13\null }.
In particular, $\UChain{n}{\bullet}$ has inert initial-vertex operators (\lk{definition.9.2.12}{Definition\nobreakspace 9.2.12\null }).
\end{lemma}
\begin{proof}[prf:suprec-uchain-initial-vertex]
Fix $k\geq0$ and put $C_k=\UChain{n}{k}$.
Naturality of $\theta$ (\lk{section*.1139}{Proposition\nobreakspace 9.2.11\null \nobreakspace\textup{{\textup  {(i)}}\null }}) along $e_0\colon[0]\to[k]$ evaluated at $\id_{C_k}$ gives the equivalences
\[
  \theta_0(e_0^*)\simeq u_k(0)\simeq\id_{C_k}\simeq\operatorname{str}_{C_k}^!\id_{\Univ{n}}=\theta_0(\operatorname{str}_{C_k})
\]
(\lk{construction.9.2.5}{Construction\nobreakspace 9.2.5\null }, \lk{notation.3.1.13}{Notation\nobreakspace 3.1.13\null }, \lk{lemma.3.1.5}{Lemma\nobreakspace 3.1.5\null }).
Since $\theta_0$ is an equivalence, $e_0^*\simeq\operatorname{str}_{C_k}$, which is inert (\lk{notation.3.1.13}{Notation\nobreakspace 3.1.13\null }).
Now let $\alpha\colon[l]\to[k]$ be a morphism in $\Delta$ with $\alpha(0)=0$.
Then $\alpha\circ e_0=e_0$, so $e_0^*\circ\alpha^*\simeq e_0^*$ with both first-vertex operators inert.
Hence $\alpha^*$ is inert by right cancellation (\lk{section*.86}{Proposition\nobreakspace 1.2.15\null \nobreakspace\textup{{\textup  {(iv)}}\null }}).
\end{proof}

\begin{corollary}[Chains of molecules from the $n$-globe]
\label{cor:suprec-uchain-nerve}
For every $n\geq0$, evaluating $\theta$ of \lk{section*.1139}{Proposition\nobreakspace 9.2.11\null \nobreakspace\textup{{\textup  {(i)}}\null }} at $D=c_n$ yields an equivalence of simplicial spaces
\[
  \theta_{c_n}\colon\Map(c_n,\UChain{n}{\bullet})\xrightarrow{\ \simeq\ }\Fun([\bullet],\Mol_n)^{\simeq}.
\]
\end{corollary}
\begin{proof}[prf:suprec-uchain-nerve]
Since $c_n\in\Free_n$ (\lk{lemma.2.1.9}{Lemma\nobreakspace 2.1.9\null }), evaluating \lk{section*.1139}{Proposition\nobreakspace 9.2.11\null \nobreakspace\textup{{\textup  {(i)}}\null }} at $D=c_n$ yields the equivalence $\theta_{c_n}\colon\Map(c_n,\UChain{n}{\bullet})\xrightarrow{\simeq}\Mol(c_n)_\bullet=\Fun([\bullet],\Mol_n)^{\simeq}$ (\lk{definition.3.1.1}{Definition\nobreakspace 3.1.1\null }).
\end{proof}

\begin{notation}[Delooping of a monoid with trivial units]
\label{not:suprec-monoid-deloop}
For a small discrete monoid $M$ whose only invertible element is the identity, write $\Bdeloop{1}M\in\Catn{1}$ for the object whose complete Segal nerve (\lk{theorem.A.3.6}{Theorem\nobreakspace A.3.6\null }) is the ordinary nerve of the one-object category with set of arrows $M$ and composition $y\circ x=xy$ for successive arrows $x,y$.
\end{notation}

\begin{remark}[Cells of $\Bdeloop{1}M$]
\label{rem:suprec-monoid-deloop-cells}
By \lk{theorem.A.3.6}{Theorem\nobreakspace A.3.6\null }, $\Map(c_0,\Bdeloop{1}M)\simeq\ast$ and $\Map(c_1,\Bdeloop{1}M)\simeq M$, with composition given by multiplication in $M$.
For $M=\N$, its ordinary nerve is the bar construction $\operatorname{Bar}_\bullet(\N)$.
By \lk{construction.2.3.6}{Construction\nobreakspace 2.3.6\null } in dimension one, this simplicial space is $G_\N$, the complete Segal nerve of $\Bdeloop{1}\N$ from \lk{definition.2.3.11}{Definition\nobreakspace 2.3.11\null }.
Full faithfulness of the complete Segal nerve identifies the two deloopings.
\end{remark}

\begin{proposition}[The universal chain object in dimension one]
\label{prop:suprec-universal-dim-one}
Write $\N^{\ast}$ for the free monoid of finite words $(m_1,\ldots,m_p)$ ($p\geq0$, $m_r\in\N$) on $\N$ under concatenation.
Then, with the notation of \lk{notation.9.2.16}{Notation\nobreakspace 9.2.16\null },
\[
  \Univ{1}\simeq\Bdeloop{1}\N,
  \qquad
  \UChain{1}{1}\simeq\Bdeloop{1}\N^{\ast}.
\]
Under the equivalence $\Map(c_1,\UChain{1}{\bullet})\simeq\Fun([\bullet],\Delta^{\Act})^{\simeq}$ of \lk{corollary.9.2.15}{Corollary\nobreakspace 9.2.15\null } and \lk{corollary.3.3.21}{Corollary\nobreakspace 3.3.21\null }, each cell $m\in\N$ corresponds to $[m]\in\Delta^{\Act}$, and each word $(m_1,\ldots,m_p)\in\N^{\ast}$ corresponds to the active map
\[
  [p]\xactto[\alpha]{}[m_1+\cdots+m_p],
  \qquad
  \alpha(i)=m_1+\cdots+m_i\quad(0\leq i\leq p).
\]
The face $d_0\colon\Bdeloop{1}\N^{\ast}\to\Bdeloop{1}\N$ sends $(m_1,\ldots,m_p)$ to $m_1+\cdots+m_p$, and $d_1\colon\Bdeloop{1}\N^{\ast}\to\Bdeloop{1}\N$ sends $(m_1,\ldots,m_p)$ to its length $p$.
\end{proposition}
\begin{proof}[prf:suprec-universal-dim-one]
\emph{Step~1: words and their supports.}
For a small set $S$, write $X_S=(\ast,S,\mathrm{const})$ for the one-object $1$-computad and $S^{\ast}$ for the free monoid on $S$.
By the Pasting Theorem (\lk{section*.549}{Theorem\nobreakspace 6.1.12\null \nobreakspace\textup{{\textup  {(ii)}}\null }}, \lk{corollary.6.1.14}{Corollary\nobreakspace 6.1.14\null }), this discrete computad realizes as its ordinary free category $\Bdeloop{1}S^{\ast}$, with composition given by concatenation.
A word $(x_1,\ldots,x_p)\in S^{\ast}$ factors as
\[
  c_1\xactto[a_p]{}[p]\xinertto[g]\Bdeloop{1}S^{\ast},
\]
where $a_p$ is the active mark of $[p]$ (\lk{definition.3.3.20}{Definition\nobreakspace 3.3.20\null }, \lk{corollary.3.3.21}{Corollary\nobreakspace 3.3.21\null }) and $g$ is induced by the computad map labelling the successive edges of $[p]$ by $x_1,\ldots,x_p$ (\lk{theorem.2.6.2}{Theorem\nobreakspace 2.6.2\null }).
This also describes the empty word, for which $p=0$.

\emph{Step~2: degrees zero and one.}
By \lk{lemma.2.7.3}{Lemma\nobreakspace 2.7.3\null }, $U_1(\{\bullet\})\simeq X_\ast$.
Since $\ast^{\ast}=\N$, Step~1 gives $\Univ{1}\simeq\Bdeloop{1}\N$, matching $m\in\N$ with $([m],a_m)\in\Mol_1$.
By \lk{notation.9.2.16}{Notation\nobreakspace 9.2.16\null } and \lk{theorem.A.3.6}{Theorem\nobreakspace A.3.6\null }, $\Map(c_0,\Bdeloop{1}\N)\simeq\ast$ and $\Map(c_1,\Bdeloop{1}\N)\simeq\N$, with composition given by addition and identities by $0$.
Hence \lk{proposition.2.7.2}{Proposition\nobreakspace 2.7.2\null } gives $\Gen_0(U_1(\Bdeloop{1}\N))\simeq\ast$ and
\[
  \Gen_1\bigl(U_1(\Bdeloop{1}\N)\bigr)\simeq\Map(c_1,\Bdeloop{1}\N)\mathop{\times}_{\ast}\ast\simeq\N,
\]
so $U_1(\Univ{1})\simeq X_{\N}$.
Step~1 therefore yields $\UChain{1}{1}=\Free U_1(\Univ{1})\simeq\Bdeloop{1}\N^{\ast}$.

\emph{Step~3: faces and active maps.}
Put $B=\Bdeloop{1}\N$, so that $d_0\simeq\varepsilon_B$ (\lk{section*.1140}{Proposition\nobreakspace 9.2.11\null \nobreakspace\textup{{\textup  {(ii)}}\null }}).
The counit $\varepsilon_B$ corresponds to $\id_{U_1B}$ under the adjunction equivalence $\Map_{\Cpd_1}(-,U_1B)\simeq\Map(\Free(-),B)$ of \lk{proposition.2.7.2}{Proposition\nobreakspace 2.7.2\null }, which gives the equivalences
\[
  \Map(c_1,d_0)\circ\gamma\simeq\Map(c_1,\varepsilon_B)\circ\gamma\simeq\pr_1\colon\Gen_1(U_1B)\xrightarrow{\ \simeq\ }\Map(c_1,B)=\N.
\]
Under the identification $\Gen_1(U_1B)\simeq\N$ of Step~2, the projection $\pr_1$ is $\id_{\N}$.
Thus $d_0$ sends each generator $m\in\N$ to $m$.
Since composition in $\Bdeloop{1}\N$ is addition with identity $0$ (Step~2), $d_0(m_1,\ldots,m_p)=m_1+\cdots+m_p$.
Since $\delta^1=e_0\colon[0]\to[1]$, \lk{lemma.9.2.14}{Lemma\nobreakspace 9.2.14\null } identifies $d_1=(\delta^1)^*$ with the structure functor $\operatorname{str}_{\UChain{1}{1}}=\Free(!_{X_{\N}})$ of \lk{notation.3.1.13}{Notation\nobreakspace 3.1.13\null }, which sends each generator $m\in\N$ to $1\in\N$.
The same composition law gives $d_1(m_1,\ldots,m_p)=p$.

Finally, let $w=(m_1,\ldots,m_p)\in\N^{\ast}$ represent $x_w=g_w\circ a_p\colon c_1\xactto[a_p]{}[p]\xinertto[g_w]\UChain{1}{1}$.
Put $l=m_1+\cdots+m_p$, and let $\alpha\colon[p]\actto[l]$ be the active map displayed in the statement (\lk{section*.113}{Proposition\nobreakspace 1.3.9\null \nobreakspace\textup{{\textup  {(i)}}\null }}), so that $\alpha\circ a_p=a_l$.
For $p=0$, we have $l=0$ and $[0]=c_0$, so $\Map(c_0,\Bdeloop{1}\N)\simeq\ast$ yields $d_0\circ g_w\simeq\operatorname{str}_{[0]}\circ\alpha$.
For $p\geq1$, for every $1\leq r\leq p$, both $d_0\circ g_w$ and $\operatorname{str}_{[l]}\circ\alpha$ send the elementary edge $(r-1\to r)$ of $[p]$ to $m_r\in\N$, so $[p]\simeq c_1\amalg_{c_0}\cdots\amalg_{c_0}c_1$ (\lk{section*.51}{Proposition\nobreakspace 1.1.21\null \nobreakspace\textup{{\textup  {(ii)}}\null }}) and $\Map(c_0,\Bdeloop{1}\N)\simeq\ast$ yield $d_0\circ g_w\simeq\operatorname{str}_{[l]}\circ\alpha$.
Because $g_w$ and $\operatorname{str}_{[l]}$ are inert while $\alpha$ is active, \lk{construction.9.2.5}{Construction\nobreakspace 9.2.5\null }, \lk{section*.1135}{Proposition\nobreakspace 9.2.6\null \nobreakspace\textup{{\textup  {(ii)}}\null }}, \lk{lemma.3.1.5}{Lemma\nobreakspace 3.1.5\null }, and \lk{lemma.3.1.6}{Lemma\nobreakspace 3.1.6\null } identify $g_w^!u_1$ with $\alpha\colon\id_{[p]}\to([l],\alpha)$ in $\Mol([p])$.
Applying $a_p^!$ identifies $\theta_1(x_w)=x_w^!u_1\simeq a_p^!(g_w^!u_1)$ with $\alpha\colon([p],a_p)\to([l],a_l)$ in $\Mol_1\simeq\Delta^{\Act}$.
\end{proof}

\begin{construction}[Truncation comparison for universal chains]
\label{con:suprec-uchain-truncation-map}
Let $0\leq m\leq n$.
Regard the $m$-truncation $(\UChain{n}{\bullet})_{\leq m}$ as a simplicial object in $\Free_m$ (\lk{corollary.2.6.9}{Corollary\nobreakspace 2.6.9\null }), and for $D\in\Free_m$ and $k\geq0$, write $\Mol^{(m)}(D)_k$ for chains of molecules in dimension $m$ (\lk{notation.9.2.1}{Notation\nobreakspace 9.2.1\null }).
Define the natural transformation of simplicial presheaves $\tau_{n,m}\colon\Map(-,(\UChain{n}{\bullet})_{\leq m})\to\Map(-,\UChain{m}{\bullet})$ on $\Free_m$ as the composite
\begin{equations*}[rL]
  \Map\bigl(D,(\UChain{n}{k})_{\leq m}\bigr)
  &\longrightarrow\Map(D,\UChain{n}{k})\\
  &\xrightarrow{\ \theta_k\ }\Mol(D)_k
  \xleftarrow{\ \simeq\ }\Mol^{(m)}(D)_k
  \xleftarrow{\ \theta_k^{(m)}\ }\Map(D,\UChain{m}{k}),
\end{equations*}
formed from the truncation-counit map (\lk{section*.72}{Lemma\nobreakspace 1.1.29\null \nobreakspace\textup{{\textup  {(iii)}}\null }}), the representability map $\theta$ (\lk{section*.1139}{Proposition\nobreakspace 9.2.11\null \nobreakspace\textup{{\textup  {(i)}}\null }}), and the inverses of dimension change (\lk{lemma.3.1.9}{Lemma\nobreakspace 3.1.9\null }) and $\theta^{(m)}$ (\lk{section*.1139}{Proposition\nobreakspace 9.2.11\null \nobreakspace\textup{{\textup  {(i)}}\null }}).
\end{construction}

\begin{corollary}[Universal chains commute with truncation]
\label{cor:suprec-uchain-truncation}
For every $0\leq m\leq n$, the transformation $\tau_{n,m}$ of \lk{construction.9.2.19}{Construction\nobreakspace 9.2.19\null } is an equivalence.
There is an equivalence
\[
  \operatorname{trunc}_{n,m}\colon(\UChain{n}{\bullet})_{\leq m}\longrightarrow\UChain{m}{\bullet}
\]
in $\Fun(\Delta^{\op},\Free_m)$, unique up to contractible choice with $(\yo_{\Free_m})_*\operatorname{trunc}_{n,m}\simeq\tau_{n,m}$.
\end{corollary}
\begin{proof}[prf:suprec-uchain-truncation]
For every $D\in\Free_m$ and every $k\geq0$, the four maps defining $\tau_{n,m}$ in \lk{construction.9.2.19}{Construction\nobreakspace 9.2.19\null } are equivalences natural in $D\in\Free_m^{\op}$ and $[k]\in\Delta^{\op}$ by \lk{section*.72}{Lemma\nobreakspace 1.1.29\null \nobreakspace\textup{{\textup  {(iii)}}\null }}, \lk{section*.1139}{Proposition\nobreakspace 9.2.11\null \nobreakspace\textup{{\textup  {(i)}}\null }}, and \lk{lemma.3.1.9}{Lemma\nobreakspace 3.1.9\null }.
Hence $\tau_{n,m}\colon \yo_{\Free_m}\circ(\UChain{n}{\bullet})_{\leq m}\xrightarrow{\simeq}\yo_{\Free_m}\circ\UChain{m}{\bullet}$ is an equivalence in $\Fun(\Delta^{\op},\Fun(\Free_m^{\op},\Spa))$.
Because $(\yo_{\Free_m})_*\colon\Fun(\Delta^{\op},\Free_m)\to\Fun(\Delta^{\op},\Fun(\Free_m^{\op},\Spa))$ is fully faithful (\lk{lemma.9.2.2}{Lemma\nobreakspace 9.2.2\null }), $\tau_{n,m}$ lifts uniquely up to contractible choice to a morphism $\operatorname{trunc}_{n,m}\colon(\UChain{n}{\bullet})_{\leq m}\to\UChain{m}{\bullet}$, and this lift is an equivalence in $\Fun(\Delta^{\op},\Free_m)$.
\end{proof}

\section{Tail supports and Cofree Recognition}\label{sec:suprec-recognition}

To assemble the degreewise support-chain maps $\theta_k$ of a simplicial free category with inert initial-vertex operators (\lk{definition.9.2.12}{Definition\nobreakspace 9.2.12\null }) into a simplicial natural transformation, we organize all iterated $d_0$-faces into a single Grothendieck fibration over $\Delta^{\op}$.

\begin{construction}[The tail category]
\label{con:suprec-tail-category}
Define $\cT^{\op}$ to be the full subcategory of $\Fun([1],\Delta)$ spanned, for all $0\leq j\leq k$, by the tail inclusions $t_{k,j}=(\delta^0)^j\colon[k-j]\hookrightarrow[k]$ ($r\mapsto j+r$), and write $(k,j)$ for the object $t_{k,j}$ of the opposite category $\cT$.
Set $\pi=(\ev_1)^{\op}\colon\cT\to\Delta^{\op}$ and define the \emph{tail functor} $\tau=(\ev_0)^{\op}\colon\cT\to\Delta^{\op}$, so that $\pi(k,j)=[k]$ and $\tau(k,j)=[k-j]$.
Define the \emph{tail-inclusion transformation} $\iota\colon\pi\Rightarrow\tau$ as the opposite of the tautological natural transformation $\ev_0\Rightarrow\ev_1$ on $\cT^{\op}\hookrightarrow\Fun([1],\Delta)$, with component $t_{k,j}^{\op}\colon[k]\to[k-j]$ at $(k,j)$.
\end{construction}

\begin{lemma}[The tail category is a Grothendieck fibration over $\Delta^{\op}$]
\label{lem:suprec-tail-category}
For the category $\cT$ and functors $\pi$, $\tau$ of \lk{construction.9.3.1}{Construction\nobreakspace 9.3.1\null }, the following hold:
\begin{enumerate}[label=\textup{(\roman*)}]
  \item\ilb{item:suprec-tail-category-morphisms-fibres}
    a morphism $(k,j)\to(l,i)$ in $\cT$ is determined uniquely by a morphism $\alpha\colon[l]\to[k]$ of $\Delta$ satisfying $j\leq\alpha(i)$; in particular, the fibre of $\pi$ over $[k]$ is the poset $[k]$, with unique morphism $(k,j)\to(k,j')$ over $\id_{[k]}$ whenever $j\leq j'$;
  \item\ilb{item:suprec-tail-category-grothendieck-fibration-tails}
    $\pi\colon\cT\to\Delta^{\op}$ is a Grothendieck fibration, in which a morphism $(k,j)\to(l,i)$ over $\alpha^{\op}\colon[k]\to[l]$ is cartesian if and only if $j=\alpha(i)$, and $\mathrm{N}(\cT)\to\mathrm{N}(\Delta^{\op})$ is a cartesian fibration classified by $\mathrm{inc}_\Delta\colon\Delta\to\CatInf$, $[k]\mapsto[k]$;
  \item\ilb{item:suprec-tail-category-operators-cartesian-fibre-morphisms}
    $\tau$ sends the $\pi$-cartesian morphism $(k,\alpha(i))\to(l,i)$ over $\alpha^{\op}$ to $\beta^{\op}$ where $\beta\colon[l-i]\to[k-\alpha(i)]$ satisfies $\beta(0)=0$, and sends every fibre morphism $(k,j)\to(k,j')$ with $j\leq j'$ to $((\delta^0)^{j'-j})^{\op}\colon[k-j]\to[k-j']$;
  \item\ilb{item:suprec-tail-category-iterated-first-face-maps-transformation}
    for every simplicial object $Z_\bullet$, the natural transformation $Z\circ\iota$ has component $Z(t_{k,j}^{\op})=d_0^j\colon Z_k\to Z_{k-j}$ at $(k,j)$.
\end{enumerate}
\end{lemma}
\begin{proof}[prf:suprec-tail-category]
Functoriality of $\pi$ and $\tau$ and naturality of $\iota\colon\pi\Rightarrow\tau$ follow from the inclusion $\cT^{\op}\hookrightarrow\Fun([1],\Delta)$.
Because $t_{k,j}\colon[k-j]\hookrightarrow[k]$ is monic in $\Delta$ with image $\{j,\ldots,k\}$, a morphism $\alpha\colon[l]\to[k]$ lifts to a commutative square $\alpha\circ t_{l,i}=t_{k,j}\circ\beta$ if and only if $\alpha(\{i,\ldots,l\})\subseteq\{j,\ldots,k\}$.
By monotonicity, this is equivalent to $j\leq\alpha(i)$, and then $\beta$ is unique.
Taking $\alpha=\id_{[k]}$ proves~\lk{section*.1146}{\textup{{\textup  {(i)}}\null }}.

For~\lk{section*.1147}{\textup{{\textup  {(ii)}}\null }}, every morphism $(m,h)\to(l,i)$ over $(\delta\circ\alpha)^{\op}$ satisfies $h\leq\delta(\alpha(i))$ and therefore factors uniquely over $\delta^{\op}$ through the morphism $(k,\alpha(i))\to(l,i)$ over $\alpha^{\op}$.
Hence the latter is cartesian, and $\pi$ is a Grothendieck fibration.
Cartesian lifts are unique up to isomorphism and the fibres of $\pi$ are posets, so every cartesian morphism $(k,j)\to(l,i)$ over $\alpha^{\op}$ satisfies $j=\alpha(i)$.
It follows that $\mathrm{N}(\cT)\to\mathrm{N}(\Delta^{\op})$ is a cartesian fibration (\cite[{Example~5.1.4.2, \href{https://kerodon.net/tag/01UB}{Tag\nobreakspace 01UB}}]{Lur18}).
On simplices, $\mathrm{N}(\cT)^{\op}\to\mathrm{N}(\Delta)$ is the relative nerve of $[k]\mapsto\mathrm{N}([k]^{\op})$ (\cite[{Definition~3.2.5.2}]{Lur09}), so \cite[{Corollary~3.2.5.20}]{Lur09} and \cite[{Definition~3.3.2.2}]{Lur09} show that $\pi$ is classified by $\mathrm{inc}_\Delta\colon[k]\mapsto[k]$.

For~\lk{section*.1148}{\textup{{\textup  {(iii)}}\null }}, evaluating $t_{k,\alpha(i)}\circ\beta=\alpha\circ t_{l,i}$ at $0$ gives $\alpha(i)+\beta(0)=\alpha(i)$ and hence $\beta(0)=0$.
For a fibre morphism $(k,j)\to(k,j')$ with $j\leq j'$, the identity $t_{k,j}\circ(\delta^0)^{j'-j}=t_{k,j'}$ identifies $\beta=(\delta^0)^{j'-j}$.
Assertion~\lk{section*.1149}{\textup{{\textup  {(iv)}}\null }} follows from $t_{k,j}=(\delta^0)^j$.
\end{proof}

\begin{construction}[Generic tail factorization]
\label{con:suprec-tail-factorization}
Let $Z\colon B=P\times\Delta^{\op}\to\Free_n$ be a $P$-family (\lk{definition.9.2.13}{Definition\nobreakspace 9.2.13\null }).
Pulling back $\pi$, $\tau$, and $\iota$ of \lk{construction.9.3.1}{Construction\nobreakspace 9.3.1\null } along $\pr_2\colon B\to\Delta^{\op}$ gives the cartesian fibration $\pi_B=\id_P\times\pi\colon\cT_B=P\times\cT\to B$ (\lk{section*.1147}{Lemma\nobreakspace 9.3.2\null \nobreakspace\textup{{\textup  {(ii)}}\null }}, \cite[{Remark~5.1.4.6, \href{https://kerodon.net/tag/01UF}{Tag\nobreakspace 01UF}}]{Lur18}), the functor $\tau_B=\id_P\times\tau\colon\cT_B\to B$, and the transformation $\iota_B=\id_P\times\iota\colon\pi_B\Rightarrow\tau_B$.
Write $\mathrm{Tl}_Z\colon\cT_B\to\Fun([1],\Free_n)$ for the transpose of $Z\circ\iota_B$, with $\ev_0\circ\mathrm{Tl}_Z=Z\circ\pi_B$ and $\ev_1\circ\mathrm{Tl}_Z=Z\circ\tau_B$.
Let $S\colon\Fun([1],\Free_n)\to\cA_n$ be the active-factor functor of \lk{construction.9.2.7}{Construction\nobreakspace 9.2.7\null }.
The identification $\ev_0\circ S\simeq\ev_0$ yields the coherent identification $\ev_0\circ S\circ\mathrm{Tl}_Z\simeq Z\circ\pi_B$.
Forming the pullback cartesian fibration $q_B\colon\cA_Z=B\times_{\Free_n}\cA_n\to B$ along $Z$ (\lk{lemma.3.1.3}{Lemma\nobreakspace 3.1.3\null }), this identification defines the \emph{tail factorization} functor
\[
  \Phi_B=(\pi_B,S\circ\mathrm{Tl}_Z)\colon\cT_B\longrightarrow\cA_Z
\]
over $B$.
\end{construction}

\begin{lemma}[The tail factorization preserves cartesian edges]
\label{lem:suprec-tail-cartesian}
Let $Z\colon B=P\times\Delta^{\op}\to\Free_n$ be a $P$-family (\lk{definition.9.2.13}{Definition\nobreakspace 9.2.13\null }).
Then the functor $\Phi_B\colon\cT_B\to\cA_Z$ of \lk{construction.9.3.3}{Construction\nobreakspace 9.3.3\null } sends every $\pi_B$-cartesian edge of $\cT_B$ to a $q_B$-cartesian edge of $\cA_Z$.
\end{lemma}
\begin{proof}[prf:suprec-tail-cartesian]
By \lk{section*.1147}{Lemma\nobreakspace 9.3.2\null \nobreakspace\textup{{\textup  {(ii)}}\null }} and \cite[{Remark~5.1.4.6, \href{https://kerodon.net/tag/01UF}{Tag\nobreakspace 01UF}}]{Lur18}, every $\pi_B$-cartesian edge of $\cT_B$ is equivalent to $e=(\varphi,f)\colon(x,(k,\alpha(i)))\to(x',(l,i))$ for a morphism $\varphi\colon x\to x'$ in $P$ and the $\pi$-cartesian morphism $f\colon(k,\alpha(i))\to(l,i)$ over $\alpha^{\op}\colon[k]\to[l]$ in $\cT$.
By \lk{section*.1148}{Lemma\nobreakspace 9.3.2\null \nobreakspace\textup{{\textup  {(iii)}}\null }}, $\tau_B(e)=(\varphi,\beta^{\op})$ with $\beta(0)=0$.
Since $Z$ is a $P$-family in $\Fun^{\Inert}_0(\Delta^{\op},\Free_n)$ (\lk{definition.9.2.13}{Definition\nobreakspace 9.2.13\null }), the target arrow
\[
  r=Z(\varphi,\beta^{\op})\simeq Z(\varphi,\id_{[l-i]})\circ Z(\id_x,\beta^{\op})
\]
of $\mathrm{Tl}_Z(e)$ is inert (\lk{section*.84}{Proposition\nobreakspace 1.2.15\null \nobreakspace\textup{{\textup  {(ii)}}\null }}).
Hence $S(\mathrm{Tl}_Z(e))$ is $\ev_0$-cartesian by \lk{lemma.9.2.8}{Lemma\nobreakspace 9.2.8\null }, so $\Phi_B(e)$ is $q_B$-cartesian in the pullback $\cA_Z$.
\end{proof}

\begin{construction}[The tail-support comparison]
\label{con:suprec-tail-support-comparison}
Let $Z\colon B=P\times\Delta^{\op}\to\Free_n$ be a $P$-family (\lk{definition.9.2.13}{Definition\nobreakspace 9.2.13\null }).
Work in the shifted universe pair $(\mathcal U_1,\mathcal U_2)$ of \lk{convention.1.1.1}{Convention\nobreakspace 1.1.1\null }, where $B$, $\Free_n$, and $\CatInf$ are small relative to $\mathcal U_2$.
The cartesian fibrations $\pi_B\colon\cT_B\to B$ and $q_B\colon\cA_Z\to B$ of \lk{construction.9.3.3}{Construction\nobreakspace 9.3.3\null } classify $\mathrm{inc}_\Delta\circ\pr_2^{\op}$ and $\Mol\circ Z^{\op}$, respectively (\lk{section*.1147}{Lemma\nobreakspace 9.3.2\null \nobreakspace\textup{{\textup  {(ii)}}\null }}, \lk{definition.3.1.4}{Definition\nobreakspace 3.1.4\null }, \lk{corollary.3.1.17}{Corollary\nobreakspace 3.1.17\null }, \cite[{Proposition~3.2.1.4}]{Lur09}, \cite[{Definition~3.3.2.2}]{Lur09}).
By \lk{lemma.9.3.4}{Lemma\nobreakspace 9.3.4\null }, $\Phi_B\colon\cT_B\to\cA_Z$ is a morphism of cartesian fibrations over $B$; write
\[
  \chi_Z\colon\mathrm{inc}_\Delta\circ\pr_2^{\op}\Longrightarrow\Mol\circ Z^{\op}
  \qquad\text{in }\Fun(B^{\op},\CatInf)
\]
for its straightening over $B$ (\cite[{Theorem~3.2.0.1}]{Lur09}).
Define the \emph{tail-support comparison}
\[
  \sigma_Z\colon\Map\bigl(-,Z(-)\bigr)\longrightarrow\Mol(-)_{\pr_2(-)}
  \qquad\text{in }\Fun\bigl(P\times\Delta^{\op},\Fun(\Free_n^{\op},\Spa)\bigr)
\]
(\lk{notation.9.2.1}{Notation\nobreakspace 9.2.1\null }) to be the composite natural transformation
\begin{equations*}[rL]
  \Map\bigl(-,Z(-)\bigr)
  &\xrightarrow{\ \Mol\ }
  \Fun\bigl(\Mol(Z(-)),\Mol(-)\bigr)^{\simeq}\\
  &\xrightarrow{\ \chi_Z^*\ }
  \Fun\bigl(\mathrm{inc}_\Delta\circ\pr_2^{\op}(-),\Mol(-)\bigr)^{\simeq}
  =\Mol(-)_{\pr_2(-)}
\end{equations*}
given by functoriality of $\Mol$ followed by precomposition with $\chi_Z$.
At $b=(x,[k])\in B$ and $D\in\Free_n$, the map $\sigma_{Z,b}(D)$ sends $f\colon D\to Z_b$ to $f^!\circ\chi_{Z,b}\in\Mol(D)_k$.
\end{construction}

\begin{theorem}[Tail supports]
\label{thm:suprec-tail-supports}
Let $Z\colon P\times\Delta^{\op}\to\Free_n$ be a $P$-family (\lk{definition.9.2.13}{Definition\nobreakspace 9.2.13\null }).
The tail-support comparison
\[
  \sigma_Z\colon\Map\bigl(-,Z(-,-)\bigr)\longrightarrow\Mol(-)_\bullet\circ\pr_2
  \qquad\text{in }\Fun\bigl(P\times\Delta^{\op},\Fun(\Free_n^{\op},\Spa)\bigr)
\]
of \lk{construction.9.3.5}{Construction\nobreakspace 9.3.5\null } is independent of the choice of factorization inverse $s$ up to contractible choice, and satisfies the following properties:
\begin{enumerate}[label=\textup{(\roman*)}]
  \item\ilb{item:suprec-tail-supports-simplicial-support-comparison}
    for every $x\in P$ and every $k\geq0$, the component $\sigma_{Z,(x,[k])}\colon\Map(-,Z(x,[k]))\to\Mol(-)_k$ is equivalent to the support-chain map $\theta_k$ of the $d_0$-tower $Z(x,-)$ (\lk{construction.9.2.5}{Construction\nobreakspace 9.2.5\null });
  \item\ilb{item:suprec-tail-supports-naturality-inert-parameter-transformations}
    formation of $\sigma_Z$ commutes with pullback along every functor $P'\to P$; in particular, $\sigma_Z$ restricts to $\sigma_{Z(x,-)}$ at every $x\in P$, and $\sigma_{Z'}\circ\varphi_*\simeq\sigma_Z$ for every morphism $\varphi\colon Z_\bullet\to Z'_\bullet$ in $\Fun^{\Inert}_0(\Delta^{\op},\Free_n)$.
\end{enumerate}
In particular, taking $P=\ast$ yields for every $Z_\bullet\in\Fun^{\Inert}_0(\Delta^{\op},\Free_n)$ a morphism of simplicial presheaves $\sigma_Z\colon\Map(-,Z_\bullet)\to\Mol(-)_\bullet$ whose degree-$k$ component is $\theta_k$.
\end{theorem}
\begin{proof}[prf:suprec-tail-supports]
Fix $x\in P$.
We prove by induction on $k\geq0$ that $\chi_{Z,(x,[k])}\in\Mol(Z_{(x,[k])})_k$ is equivalent to $u_k$ of \lk{construction.9.2.5}{Construction\nobreakspace 9.2.5\null } for the $d_0$-tower $Z(x,-)$.
On the fibre $\{b\}\times[k]$ over $b=(x,[k])$, $\mathrm{Tl}_Z$ restricts to $j\mapsto(d_0^j\colon Z_b\to Z_{(x,[k-j])})$ (\lk{section*.1149}{Lemma\nobreakspace 9.3.2\null \nobreakspace\textup{{\textup  {(iv)}}\null }}).
For every $k\geq0$, $\chi_{Z,(x,[k])}(0)$ is the active factor of $\id_{Z_{(x,[k])}}$, which is equivalent to $\id_{Z_{(x,[k])}}$ by uniqueness of active--inert factorizations (\lk{section*.88}{Proposition\nobreakspace 1.2.15\null \nobreakspace\textup{{\textup  {(vi)}}\null }}).
At $k=0$, this gives $\chi_{Z,(x,[0])}\simeq u_0$.
For $k\geq1$, it shows that $\chi_{Z,(x,[k])}$ is a chain with initial vertex $(Z_{(x,[k])},\id_{Z_{(x,[k])}})$.
Naturality of $\chi_Z$ along $(\id_x,\delta^0)$ and the induction hypothesis give the equivalences
\[
  (\delta^0)^*\chi_{Z,(x,[k])}\simeq d_0^!\chi_{Z,(x,[k-1])}\simeq d_0^!u_{k-1}.
\]
By \lk{lemma.9.2.4}{Lemma\nobreakspace 9.2.4\null }, we obtain $\chi_{Z,(x,[k])}\simeq u_k$, and hence $\sigma_{Z,(x,[k])}\simeq\theta_k$.
This proves~\lk{section*.1152}{\textup{{\textup  {(i)}}\null }}.

Every step of \lk{construction.9.3.3}{Construction\nobreakspace 9.3.3\null } and \lk{construction.9.3.5}{Construction\nobreakspace 9.3.5\null } commutes with pullback along every functor $P'\to P$, up to the contractible choice of the factorization inverse $s$.
Taking $P'=\ast\xrightarrow{x}P$ shows that $\sigma_Z$ restricts to $\sigma_{Z(x,-)}$, and taking $P=[1]$ yields $\sigma_{Z'}\circ\varphi_*\simeq\sigma_Z$ for every morphism $\varphi\colon Z_\bullet\to Z'_\bullet$ in $\Fun^{\Inert}_0(\Delta^{\op},\Free_n)$.
This proves~\lk{section*.1153}{\textup{{\textup  {(ii)}}\null }}.
\end{proof}

\begin{corollary}[Comparison with the universal object]
\label{cor:suprec-uchain-classifier}
Let $Z\colon P\times\Delta^{\op}\to\Free_n$ be a $P$-family (\lk{definition.9.2.13}{Definition\nobreakspace 9.2.13\null }).
\begin{enumerate}[label=\textup{(\roman*)}]
  \item\ilb{item:suprec-uchain-classifier-parameterized-naturality}
    There is a morphism
    \[
      \Psi_Z\colon Z\longrightarrow\UChain{n}{\bullet}\circ\pr_2
      \qquad\text{in }\Fun(P\times\Delta^{\op},\Free_n),
    \]
    unique up to contractible choice with $(\theta\circ\pr_2)\circ(\Psi_Z)_*\simeq\sigma_Z$ (\lk{section*.1139}{Proposition\nobreakspace 9.2.11\null \nobreakspace\textup{{\textup  {(i)}}\null }}, \lk{construction.9.3.5}{Construction\nobreakspace 9.3.5\null }).
    Formation of $\Psi_Z$ commutes with pullback along every functor $P'\to P$; in particular, $\Psi_Z$ restricts to $\Psi_{Z(x,-)}$ at every $x\in P$, and $\Psi_{Z'}\circ\varphi\simeq\Psi_Z$ for every morphism $\varphi\colon Z_\bullet\to Z'_\bullet$ in $\Fun^{\Inert}_0(\Delta^{\op},\Free_n)$.
  \item\ilb{item:suprec-uchain-classifier-inertness-components}
    For every $x\in P$ and every $k\geq0$, the component $\Psi_{Z,(x,[k])}\colon Z(x,[k])\inertto\UChain{n}{k}$ is inert.
    In degree zero, $\Psi_{Z,(x,[0])}\colon Z(x,[0])\inertto\Univ{n}$ is equivalent to the structure functor $\operatorname{str}_{Z(x,[0])}$ (\lk{notation.3.1.13}{Notation\nobreakspace 3.1.13\null }).
\end{enumerate}
In particular, taking $P=\ast$ yields for every $Z_\bullet\in\Fun^{\Inert}_0(\Delta^{\op},\Free_n)$ a degreewise inert morphism $\Psi_Z\colon Z_\bullet\to\UChain{n}{\bullet}$, unique up to contractible choice with $\theta\circ(\Psi_Z)_*\simeq\sigma_Z$, satisfying $\Psi_{Z,0}\simeq\operatorname{str}_{Z_0}$.
\end{corollary}
\begin{proof}[prf:suprec-uchain-classifier]
\emph{Assertion~\lk{section*.1155}{\textup{{\textup  {(i)}}\null }}.}
Put $B=P\times\Delta^{\op}$.
By \lk{construction.9.3.5}{Construction\nobreakspace 9.3.5\null } and \lk{section*.1139}{Proposition\nobreakspace 9.2.11\null \nobreakspace\textup{{\textup  {(i)}}\null }}, we have $\sigma_Z\colon \yo_{\Free_n}\circ Z\to\Mol(-)_\bullet\circ\pr_2$ (\lk{notation.9.2.1}{Notation\nobreakspace 9.2.1\null }) and an equivalence $\theta\circ\pr_2\colon \yo_{\Free_n}\circ\UChain{n}{\bullet}\circ\pr_2\xrightarrow{\simeq}\Mol(-)_\bullet\circ\pr_2$.
Since $(\yo_{\Free_n})_*\colon\Fun(B,\Free_n)\to\Fun(B,\Fun(\Free_n^{\op},\Spa))$ is fully faithful (\lk{lemma.9.2.2}{Lemma\nobreakspace 9.2.2\null }), the composite $(\theta\circ\pr_2)^{-1}\circ\sigma_Z$ lifts, uniquely up to contractible choice, to a morphism $\Psi_Z\colon Z\to\UChain{n}{\bullet}\circ\pr_2$ satisfying $(\theta\circ\pr_2)\circ(\Psi_Z)_*\simeq\sigma_Z$.
Compatibility with pullback along every functor $P'\to P$ follows from \lk{section*.1153}{Theorem\nobreakspace 9.3.6\null \nobreakspace\textup{{\textup  {(ii)}}\null }}, and taking $P=[1]$ gives $\Psi_{Z'}\circ\varphi\simeq\Psi_Z$.

\emph{Assertion~\lk{section*.1156}{\textup{{\textup  {(ii)}}\null }}.}
Fix $x\in P$ and write $Z_\bullet=Z(x,-)$.
By~\lk{section*.1155}{\textup{{\textup  {(i)}}\null }}, $\Psi_{Z,(x,[k])}\simeq\Psi_{Z_\bullet,k}$.
Evaluating $\theta_0\circ(\Psi_{Z_\bullet,0})_*\simeq\sigma_{Z_\bullet,0}$ at $\id_{Z_0}$ gives the equivalences
\[
  \theta_0(\Psi_{Z_\bullet,0})\simeq\id_{Z_0}\simeq\operatorname{str}_{Z_0}^!\id_{\Univ{n}}=\theta_0(\operatorname{str}_{Z_0})
\]
(\lk{section*.1152}{Theorem\nobreakspace 9.3.6\null \nobreakspace\textup{{\textup  {(i)}}\null }}, \lk{lemma.3.1.5}{Lemma\nobreakspace 3.1.5\null }).
Since $\theta_0$ is an equivalence (\lk{section*.1139}{Proposition\nobreakspace 9.2.11\null \nobreakspace\textup{{\textup  {(i)}}\null }}), we obtain $\Psi_{Z_\bullet,0}\simeq\operatorname{str}_{Z_0}$.
For every $k\geq0$, writing $C_k=\UChain{n}{k}$, naturality of $\Psi_{Z_\bullet}$ along $e_0\colon[0]\to[k]$ and \lk{lemma.9.2.14}{Lemma\nobreakspace 9.2.14\null } give the equivalences
\[
  \operatorname{str}_{C_k}\circ\Psi_{Z_\bullet,k}\simeq e_0^*\circ\Psi_{Z_\bullet,k}\simeq\Psi_{Z_\bullet,0}\circ Z(e_0^{\op})\simeq\operatorname{str}_{Z_0}\circ Z(e_0^{\op}).
\]
Since $Z(e_0^{\op})$, $\operatorname{str}_{Z_0}$, and $\operatorname{str}_{C_k}$ are inert, $\Psi_{Z_\bullet,k}$ is inert by right cancellation (\lk{proposition.1.2.15}{Proposition\nobreakspace 1.2.15\null }\lk{section*.84}{\textup{{\textup  {(ii)}}\null }}, \lk{section*.86}{\textup{{\textup  {(iv)}}\null }}).
\end{proof}

\begin{corollary}[Classification commutes with truncation]
\label{cor:suprec-uchain-classifier-truncation}
Let $0\leq m\leq n$, and let $Z_\bullet\in\Fun^{\Inert}_0(\Delta^{\op},\Free_n)$ (\lk{definition.9.2.12}{Definition\nobreakspace 9.2.12\null }).
Then the $m$-truncation $Z^{\leq m}_\bullet=(Z_\bullet)_{\leq m}$ belongs to $\Fun^{\Inert}_0(\Delta^{\op},\Free_m)$, and the equivalence $\operatorname{trunc}_{n,m}$ of \lk{corollary.9.2.20}{Corollary\nobreakspace 9.2.20\null } satisfies
\[
  \operatorname{trunc}_{n,m}\circ(\Psi_Z)_{\leq m}\simeq\Psi_{Z^{\leq m}_\bullet}
  \qquad\text{in }\Fun(\Delta^{\op},\Free_m).
\]
\end{corollary}
\begin{proof}[prf:suprec-uchain-classifier-truncation]
By \lk{corollary.2.6.9}{Corollary\nobreakspace 2.6.9\null } and \lk{section*.93}{Lemma\nobreakspace 1.2.17\null \nobreakspace\textup{{\textup  {(i)}}\null }}, the $m$-truncation $Z^{\leq m}_\bullet$ lies in $\Fun^{\Inert}_0(\Delta^{\op},\Free_m)$, and the truncation counit $\upsilon_m\colon Z^{\leq m}_\bullet\inertto Z_\bullet$ is degreewise inert.
Write $\upsilon'_m\colon(\UChain{n}{\bullet})_{\leq m}\inertto\UChain{n}{\bullet}$ for the truncation counit of $\UChain{n}{\bullet}$.
By \lk{section*.1155}{Corollary\nobreakspace 9.3.7\null \nobreakspace\textup{{\textup  {(i)}}\null }}, we obtain the equivalences
\[
  \upsilon'_m\circ(\Psi_Z)_{\leq m}\simeq\Psi_Z\circ\upsilon_m\simeq\Psi^{(n)}_{Z^{\leq m}_\bullet}
  \qquad\text{in }\Fun(\Delta^{\op},\Free_n).
\]
Because $\Free_m\hookrightarrow\Free_n$ preserves active and inert functors (\lk{section*.97}{Lemma\nobreakspace 1.2.18\null \nobreakspace\textup{{\textup  {(i)}}\null }}, \lk{section*.94}{Lemma\nobreakspace 1.2.17\null \nobreakspace\textup{{\textup  {(ii)}}\null }}) and $\cA_m\xrightarrow{\simeq}\cA_n\times_{\Free_n}\Free_m$ (\lk{lemma.3.1.9}{Lemma\nobreakspace 3.1.9\null }), restricting the factorization inverse $s$ of \lk{construction.9.2.7}{Construction\nobreakspace 9.2.7\null } from $\Free_n$ to $\Free_m$ identifies $\sigma^{(n)}_{Z^{\leq m}_\bullet}|_{\Free_m^{\op}}\simeq\sigma^{(m)}_{Z^{\leq m}_\bullet}$ under $\Mol^{(m)}(-)_\bullet\simeq\Mol(-)_\bullet|_{\Free_m^{\op}}$.
By $(\yo_{\Free_m})_*\operatorname{trunc}_{n,m}\simeq\tau_{n,m}$ (\lk{corollary.9.2.20}{Corollary\nobreakspace 9.2.20\null }) and the definition of $\tau_{n,m}$ (\lk{construction.9.2.19}{Construction\nobreakspace 9.2.19\null }), we obtain the equivalence
\[
  \theta^{(m)}\circ\bigl(\operatorname{trunc}_{n,m}\circ(\Psi_Z)_{\leq m}\bigr)_*\simeq\sigma^{(m)}_{Z^{\leq m}_\bullet}.
\]
Uniqueness in \lk{section*.1155}{Corollary\nobreakspace 9.3.7\null \nobreakspace\textup{{\textup  {(i)}}\null }} yields $\operatorname{trunc}_{n,m}\circ(\Psi_Z)_{\leq m}\simeq\Psi_{Z^{\leq m}_\bullet}$.
\end{proof}

\begin{theorem}[Cofree Recognition]
\label{thm:suprec-cofree-recognition}
Let $n\geq0$, and let $Z_\bullet\in\Fun^{\Inert}_0(\Delta^{\op},\Free_n)$ (\lk{definition.9.2.12}{Definition\nobreakspace 9.2.12\null }), regarded as a $d_0$-tower ending at $Z_{-1}=\{\bullet\}$ (\lk{definition.9.2.3}{Definition\nobreakspace 9.2.3\null }).
The following conditions are equivalent:
\begin{enumerate}[label=\textup{(\roman*)}]
  \item\ilb{item:suprec-cofree-recognition-tail-support-comparison-equivalence}
    the tail-support comparison $\sigma_Z\colon\Map(-,Z_\bullet)\to\Mol(-)_\bullet$ of \lk{theorem.9.3.6}{Theorem\nobreakspace 9.3.6\null } is an equivalence in $\Fun(\Delta^{\op},\Fun(\Free_n^{\op},\Spa))$;
  \item\ilb{item:suprec-cofree-recognition-first-face-map}
    for every $k\geq0$, the face $d_0\colon Z_k\to Z_{k-1}$ is cofree (\lk{definition.9.1.1}{Definition\nobreakspace 9.1.1\null });
  \item\ilb{item:suprec-cofree-recognition-generator-boundary-comparison-criterion}
    for every \(k\geq0\) and \(0\leq j\leq n\), the map \(\operatorname{ct}_j(d_0\colon Z_k\to Z_{k-1})\) is an equivalence (\lk{notation.9.1.4}{Notation\nobreakspace 9.1.4\null });
  \item\ilb{item:suprec-cofree-recognition-universal-chain-comparison-equivalence}
    the comparison morphism $\Psi_Z\colon Z_\bullet\to\UChain{n}{\bullet}$ of \lk{corollary.9.3.7}{Corollary\nobreakspace 9.3.7\null } is an equivalence in $\Fun(\Delta^{\op},\Free_n)$.
\end{enumerate}
\end{theorem}
\begin{proof}[prf:suprec-cofree-recognition]
Equivalences in functor $\infty$-categories are detected pointwise (\cite[{Proposition~5.1.1.9, \href{https://kerodon.net/tag/01TB}{Tag\nobreakspace 01TB}}]{Lur18}, \lk{proposition.A.1.6}{Proposition\nobreakspace A.1.6\null }), and the degree-$k$ component of $\sigma_Z$ is $\theta_k$ (\lk{section*.1152}{Theorem\nobreakspace 9.3.6\null \nobreakspace\textup{{\textup  {(i)}}\null }}).
Hence \lk{section*.1159}{\textup{{\textup  {(i)}}\null }}$\Leftrightarrow$\lk{section*.1160}{\textup{{\textup  {(ii)}}\null }} follows from \lk{proposition.9.2.9}{Proposition\nobreakspace 9.2.9\null } across all $k\geq0$.
Applying \lk{proposition.9.1.5}{Proposition\nobreakspace 9.1.5\null } to $d_0\colon Z_k\to Z_{k-1}$ for every $k\geq0$ yields \lk{section*.1160}{\textup{{\textup  {(ii)}}\null }}$\Leftrightarrow$\lk{section*.1161}{\textup{{\textup  {(iii)}}\null }}.
Since $\theta\circ(\Psi_Z)_*\simeq\sigma_Z$ with $\theta$ an equivalence (\lk{section*.1155}{Corollary\nobreakspace 9.3.7\null \nobreakspace\textup{{\textup  {(i)}}\null }}, \lk{section*.1139}{Proposition\nobreakspace 9.2.11\null \nobreakspace\textup{{\textup  {(i)}}\null }}) and $(\yo_{\Free_n})_*$ is fully faithful (\lk{lemma.9.2.2}{Lemma\nobreakspace 9.2.2\null }), we obtain \lk{section*.1159}{\textup{{\textup  {(i)}}\null }}$\Leftrightarrow$\lk{section*.1162}{\textup{{\textup  {(iv)}}\null }}.
\end{proof}

\begin{corollary}[Truncation independence of the generator criterion]
\label{cor:suprec-recognition-truncation}
Let $n\geq0$, let $Z_\bullet\in\Fun^{\Inert}_0(\Delta^{\op},\Free_n)$ (\lk{definition.9.2.12}{Definition\nobreakspace 9.2.12\null }), regarded as a $d_0$-tower ending at $Z_{-1}=\{\bullet\}$ (\lk{definition.9.2.3}{Definition\nobreakspace 9.2.3\null }), and let $0\leq j\leq n$.
For every \(k\geq0\), \(\operatorname{ct}_j(d_0\colon Z_k\to Z_{k-1})\) is equivalent to \(\operatorname{ct}_j(d_0\colon(Z_k)_{\leq j}\to(Z_{k-1})_{\leq j})\).
\end{corollary}
\begin{proof}[prf:suprec-recognition-truncation]
Fix $k\geq0$.
By \lk{corollary.2.4.1}{Corollary\nobreakspace 2.4.1\null } and \lk{notation.2.6.4}{Notation\nobreakspace 2.6.4\null }, $\Gen((Z_k)_{\leq j})\simeq\Gen(Z_k)_{\leq j}$, which identifies $\Gen_j((Z_k)_{\leq j})$ with $\Gen_j(Z_k)$.
Under this identification, the truncation counit $\upsilon\colon(Z_k)_{\leq j}\inertto Z_k$ satisfies
\[
  \gamma_{\Gen(Z_k),j}\simeq\Map(c_j,\upsilon)\circ\gamma_{\Gen((Z_k)_{\leq j}),j}
\]
by \lk{definition.2.1.8}{Definition\nobreakspace 2.1.8\null }.
For every $T\in\{c_j,\partial c_j\}$ and $l\in\{k-1,k\}$, \lk{lemma.1.1.29}{Lemma\nobreakspace 1.1.29\null }\lk{section*.71}{\textup{{\textup  {(ii)}}\null }}, \lk{section*.72}{\textup{{\textup  {(iii)}}\null }} gives an equivalence $\Map(T,(Z_l)_{\leq j})\xrightarrow{\simeq}\Map(T,Z_l)$, natural in $d_0$ and $\partial$.
Hence \(\operatorname{ct}_j(d_0\colon Z_k\to Z_{k-1})\) is equivalent to \(\operatorname{ct}_j(d_0\colon(Z_k)_{\leq j}\to(Z_{k-1})_{\leq j})\).
\end{proof}

\begin{corollary}[Terminality of the universal chain object]
\label{cor:suprec-uchain-terminal}
For every $n\geq0$, $\UChain{n}{\bullet}$ is a terminal object of $\Fun^{\Inert}_0(\Delta^{\op},\Free_n)$ (\lk{definition.9.2.12}{Definition\nobreakspace 9.2.12\null }), and for every $Z_\bullet\in\Fun^{\Inert}_0(\Delta^{\op},\Free_n)$ the unique morphism $Z_\bullet\to\UChain{n}{\bullet}$ is $\Psi_Z$ (\lk{corollary.9.3.7}{Corollary\nobreakspace 9.3.7\null }).
\end{corollary}
\begin{proof}[prf:suprec-uchain-terminal]
Set $P=\Fun^{\Inert}_0(\Delta^{\op},\Free_n)$.
By \lk{section*.84}{Proposition\nobreakspace 1.2.15\null \nobreakspace\textup{{\textup  {(ii)}}\null }}, degreewise inert transformations make $P$ a subcategory of $\Fun(\Delta^{\op},\Free_n)$ containing all equivalences between its objects (\cite[{Corollary~4.1.2.12, \href{https://kerodon.net/tag/01CR}{Tag\nobreakspace 01CR}}]{Lur18} and \cite[{Definition~4.1.2.13, \href{https://kerodon.net/tag/01CS}{Tag\nobreakspace 01CS}}]{Lur18}).
By \lk{lemma.9.2.14}{Lemma\nobreakspace 9.2.14\null }, $\UChain{n}{\bullet}\in P$.
Since $P$ is large in $\mathcal U_1$, applying \lk{section*.1155}{Corollary\nobreakspace 9.3.7\null \nobreakspace\textup{{\textup  {(i)}}\null }} to the evaluation family $\ev\colon P\times\Delta^{\op}\to\Free_n$ and transposing yields a natural transformation $\Psi\colon\id_P\to\const_{\UChain{n}{\bullet}}$ in $\Fun(P,\Fun(\Delta^{\op},\Free_n))$ with components $\Psi_{Z_\bullet}$.
By \lk{section*.1156}{Corollary\nobreakspace 9.3.7\null \nobreakspace\textup{{\textup  {(ii)}}\null }} and \lk{section*.84}{Proposition\nobreakspace 1.2.15\null \nobreakspace\textup{{\textup  {(ii)}}\null }}, every component $\Psi_{Z_\bullet}$ and every composite $\Psi_{Z'_\bullet}\circ\varphi$ is degreewise inert, so $\Psi$ lies in $\Fun(P,P)$.
Every face $d_0$ of $\UChain{n}{\bullet}$ is a counit (\lk{section*.1140}{Proposition\nobreakspace 9.2.11\null \nobreakspace\textup{{\textup  {(ii)}}\null }}) and hence cofree (\lk{corollary.9.1.3}{Corollary\nobreakspace 9.1.3\null }), so $\Psi_{\UChain{n}{\bullet}}\colon\UChain{n}{\bullet}\to\UChain{n}{\bullet}$ is an equivalence by \lk{theorem.9.3.9}{Theorem\nobreakspace 9.3.9\null }.

Fix $Z_\bullet\in P$ and write $K=\Map_P(Z_\bullet,\UChain{n}{\bullet})$.
Since $\const_{\UChain{n}{\bullet}}$ sends every morphism $Z_\bullet\to\UChain{n}{\bullet}$ to $\id_{\UChain{n}{\bullet}}$, naturality of $\Psi$ gives a homotopy of maps on $K$,
\[
  (\Psi_{\UChain{n}{\bullet}})_*\simeq\bigl(K\longrightarrow\ast\xrightarrow{\;\Psi_{Z_\bullet}\;}K\bigr).
\]
Because $(\Psi_{\UChain{n}{\bullet}})_*$ is an equivalence, $K$ is contractible with basepoint $\Psi_{Z_\bullet}$.
Therefore $\UChain{n}{\bullet}$ is terminal in $P$ (\cite[{Definition~4.7.3.1, \href{https://kerodon.net/tag/02H7}{Tag\nobreakspace 02H7}}]{Lur18}, \cite[{Corollary~4.7.3.12, \href{https://kerodon.net/tag/06R2}{Tag\nobreakspace 06R2}}]{Lur18}).
\end{proof}

\begin{remark}[Universal chains are the bar resolution]
\label{rem:suprec-uchain-bar-resolution}
The adjunction $\Free\dashv U_n\colon\Cpd_n\rightleftarrows\Catn{n}$ (\lk{notation.2.7.5}{Notation\nobreakspace 2.7.5\null }) equips $U_n$ with the endomorphism monad $\Tmon{n}=U_n\Free\in\Alg(\operatorname{End}(\Cpd_n))$ and exhibits $U_n(\{\bullet\})$ as a left $\Tmon{n}$-module (\cite[{Lemma~4.7.3.1 and Proposition~4.7.3.3, p.~684}]{Lur17}).
The two-sided bar construction $\operatorname{Bar}_{\Tmon{n}}(\Tmon{n},U_n(\{\bullet\}))_\bullet$ (\cite[{Construction~4.4.2.7, p.~576}]{Lur17}, \cite[{Example~4.7.2.7, p.~678}]{Lur17}) is a simplicial object of $\operatorname{LMod}_{\Tmon{n}}(\Cpd_n)$ whose $k$-simplices are the free $\Tmon{n}$-modules $\Free_{\Tmon{n}}(\Tmon{n}^k U_n(\{\bullet\}))$.
Applying the partially defined left adjoint $F'$ of the proof of \cite[{Lemma~4.7.3.13, p.~688}]{Lur17}---which is defined on all free $\Tmon{n}$-modules via $F'(\Free_{\Tmon{n}}(C))\simeq\Free(C)$ unconditionally for every adjunction $\Free\dashv U_n$, without requiring monadicity of $U_n$---yields the comonadic bar resolution $\operatorname{Bar}^{\Free U_n}_\bullet(\{\bullet\})\in\Fun(\Delta^{\op},\Catn{n})$ with $k$-simplices $(\Free U_n)^{k+1}(\{\bullet\})\in\Free_n$.

Index the $k$-simplices by $\mathrm{LCut}$ on $\{-\infty\}\star[k]\simeq[k+1]$, as in \cite[{Example~4.7.2.7, p.~678}]{Lur17}, whose printed formula has a superfluous factor $\star[0]$.
For $k\geq1$, the face $d_0$ multiplies the leftmost two copies of $\Tmon{n}$, and $F'$ sends it to the counit $\varepsilon\colon\Free U_n\to\id$.
In degree zero, the augmentation $\Free U_n(\{\bullet\})\to\{\bullet\}$ is the counit, because $\{\bullet\}$ is terminal.
Every face $d_i$ ($1\leq i\leq k$) and every degeneracy $s_j$ ($0\leq j\leq k$) is $\Free_{\Tmon{n}}$ applied to a morphism in $\Cpd_n$, so $F'$ sends it to $\Free$ of a computad map, which is inert (\lk{theorem.2.6.2}{Theorem\nobreakspace 2.6.2\null }).
Thus $\operatorname{Bar}^{\Free U_n}_\bullet(\{\bullet\})$ belongs to $\Fun^{\Inert}_0(\Delta^{\op},\Free_n)$ (\lk{definition.9.2.12}{Definition\nobreakspace 9.2.12\null }), and its unique morphism $\Psi$ to $\UChain{n}{\bullet}$ (\lk{corollary.9.3.11}{Corollary\nobreakspace 9.3.11\null }) is an equivalence by \lk{corollary.9.1.3}{Corollary\nobreakspace 9.1.3\null } and \lk{theorem.9.3.9}{Theorem\nobreakspace 9.3.9\null }.
Hence the universal chain object $\UChain{n}{\bullet}$ is canonically equivalent to the comonadic bar resolution $\operatorname{Bar}^{\Free U_n}_\bullet(\{\bullet\})$, and \lk{corollary.9.3.11}{Corollary\nobreakspace 9.3.11\null } states that this resolution is terminal in the $\infty$-category $\Fun^{\Inert}_0(\Delta^{\op},\Free_n)$ of simplicial free categories with inert initial-vertex operators and degreewise inert natural transformations.
\end{remark}

\begin{corollary}[Gray products of universal chain objects]
\label{cor:suprec-gray-uchain}
Let $a,b\geq0$, and write $A_\bullet=\UChain{a}{\bullet}\otimes\UChain{b}{\bullet}\colon\Delta^{\op}\to\Catn{a+b}$ for the levelwise Campion Gray tensor product (\lk{theorem.4.3.40}{Theorem\nobreakspace 4.3.40\null }).
Then $A_\bullet$ belongs to $\Fun^{\Inert}_0(\Delta^{\op},\Free_{a+b})$ (\lk{definition.9.2.12}{Definition\nobreakspace 9.2.12\null }) and therefore admits a degreewise inert morphism
\[
  \Psi_{A_\bullet}\colon\UChain{a}{\bullet}\otimes\UChain{b}{\bullet}\longrightarrow\UChain{a+b}{\bullet}
\]
in $\Fun^{\Inert}_0(\Delta^{\op},\Free_{a+b})$, unique up to contractible choice.
Moreover, with the active atomic mark $t_{a,b}\colon c_{a+b}\actto c_a\otimes c_b$ of \lk{theorem.4.4.4}{Theorem\nobreakspace 4.4.4\null }, write
\begin{equations*}[c]
  f:=(\Psi_{A_\bullet})_*\circ t_{a,b}^*\circ(-\otimes-)\colon\\
  \Map(c_a,\UChain{a}{\bullet})\times\Map(c_b,\UChain{b}{\bullet})
  \longrightarrow\Map(c_{a+b},\UChain{a+b}{\bullet});
\end{equations*}
then the diagram of simplicial spaces
\[
  \dg{139}{458.46674pt}{32.21999pt}{33.1089pt}
\]
commutes in $\Fun(\Delta^{\op},\Spa)$, where $\theta^{(m)}_{c_m}$ is the equivalence of \lk{corollary.9.2.15}{Corollary\nobreakspace 9.2.15\null } and $\otimes\colon\Mol_a\times\Mol_b\to\Mol_{a+b}$ is the bifunctor of \lk{section*.423}{Theorem\nobreakspace 4.4.5\null \nobreakspace\textup{{\textup  {(i)}}\null }}.
\end{corollary}
\begin{proof}[prf:suprec-gray-uchain]
\emph{Step~1: existence of $\Psi_{A_\bullet}$.}
For every $k\geq0$, $\UChain{a}{k}\otimes\UChain{b}{k}\in\Free_{a+b}$ by \lk{section*.416}{Theorem\nobreakspace 4.3.40\null \nobreakspace\textup{{\textup  {(i)}}\null }}.
For every morphism $\alpha\colon[l]\to[k]$ in $\Delta$ with $\alpha(0)=0$, the operators $\alpha^*$ on $\UChain{a}{\bullet}$ and $\UChain{b}{\bullet}$ are inert (\lk{lemma.9.2.14}{Lemma\nobreakspace 9.2.14\null }), so $A(\alpha^{\op})=\alpha^*\otimes\alpha^*$ is inert (\lk{section*.417}{Theorem\nobreakspace 4.3.40\null \nobreakspace\textup{{\textup  {(ii)}}\null }}).
Hence $A_\bullet\in\Fun^{\Inert}_0(\Delta^{\op},\Free_{a+b})$ (\lk{definition.9.2.12}{Definition\nobreakspace 9.2.12\null }), and \lk{corollary.9.3.11}{Corollary\nobreakspace 9.3.11\null } yields the degreewise inert morphism $\Psi_{A_\bullet}\colon A_\bullet\to\UChain{a+b}{\bullet}$, unique up to contractible choice.

\emph{Step~2: Gray products preserve active--inert factorizations.}
By \lk{theorem.4.4.2}{Theorem\nobreakspace 4.4.2\null }, \lk{section*.416}{Theorem\nobreakspace 4.3.40\null \nobreakspace\textup{{\textup  {(i)}}\null }}, and \lk{section*.417}{Theorem\nobreakspace 4.3.40\null \nobreakspace\textup{{\textup  {(ii)}}\null }}, $\otimes$ preserves free categories, active functors, and inert functors.
It therefore restricts, with $\Fun'([2],\Free_m)$ as in \lk{construction.9.2.7}{Construction\nobreakspace 9.2.7\null }, to a functor
\[
  \otimes\colon\Fun'([2],\Free_a)\times\Fun'([2],\Free_b)\longrightarrow\Fun'([2],\Free_{a+b})
\]
covering $\otimes\colon\Fun([1],\Free_a)\times\Fun([1],\Free_b)\to\Fun([1],\Free_{a+b})$, and induces a morphism of cartesian fibrations $\otimes_{\cA}\colon\cA_a\times\cA_b\to(\Free_a\times\Free_b)\times_{\Free_{a+b}}\cA_{a+b}$ over $\Free_a\times\Free_b$ (\lk{notation.3.1.2}{Notation\nobreakspace 3.1.2\null }, \lk{lemma.3.1.3}{Lemma\nobreakspace 3.1.3\null }).
By \lk{corollary.3.1.17}{Corollary\nobreakspace 3.1.17\null }, the functors $\Mol(-)\times\Mol(-)$ and $\Mol(-\otimes-)$ on $(\Free_a\times\Free_b)^{\op}$ take values in $\CatInf$.
Straightening over $\Free_a\times\Free_b$ in $(\mathcal U_1,\mathcal U_2)$ (\lk{definition.3.1.4}{Definition\nobreakspace 3.1.4\null }, \cite[{Theorem~3.2.0.1}]{Lur09}) therefore yields a natural transformation
\[
  \mu\colon\Mol(-)\times\Mol(-)\Longrightarrow\Mol(-\otimes-)
  \qquad\text{in }\Fun\bigl((\Free_a\times\Free_b)^{\op},\CatInf\bigr)
\]
sending $((E,u),(F,v))$ to $(E\otimes F,\,u\otimes v)$.
Because $t_{a,b}\colon c_{a+b}\actto c_a\otimes c_b$ is active (\lk{proposition.4.4.3}{Proposition\nobreakspace 4.4.3\null }), \lk{lemma.3.1.5}{Lemma\nobreakspace 3.1.5\null } gives $t_{a,b}^!\circ\mu_{c_a,c_b}\simeq\otimes\colon\Mol_a\times\Mol_b\to\Mol_{a+b}$.

\emph{Step~3: commutativity of the nerve square.}
Write $\pr_2\colon(\Free_a\times\Free_b)\times_{\Free_{a+b}}\cA_{a+b}\to\cA_{a+b}$ for the second projection.
For the factorization inverses $s_m$ and functors $S_m=d_2\circ s_m$ of \lk{construction.9.2.7}{Construction\nobreakspace 9.2.7\null }, postcomposition with the equivalence $d_1$ over $\Free_{a+b}\times\Free_{a+b}$ (\lk{section*.88}{Proposition\nobreakspace 1.2.15\null \nobreakspace\textup{{\textup  {(vi)}}\null }}) identifies $s_{a+b}\circ\otimes\simeq\otimes\circ(s_a\times s_b)$, whence $S_{a+b}\circ\otimes\simeq\pr_2\circ\otimes_{\cA}\circ(S_a\times S_b)$ over $\Free_{a+b}$, equivalently $((\ev_0,\ev_0),S_{a+b}\circ\otimes)\simeq\otimes_{\cA}\circ(S_a\times S_b)$ over $\Free_a\times\Free_b$.
Since $\mathrm{Tl}_{A_\bullet}\simeq\otimes\circ(\mathrm{Tl}_{\UChain{a}{\bullet}},\mathrm{Tl}_{\UChain{b}{\bullet}})$ on $\cT$, pulling back $\otimes_{\cA}$ along $(\UChain{a}{\bullet},\UChain{b}{\bullet})\colon\Delta^{\op}\to\Free_a\times\Free_b$ gives a morphism of cartesian fibrations $\otimes_{\cA,\Delta^{\op}}\colon\cA_{\UChain{a}{\bullet}}\times_{\Delta^{\op}}\cA_{\UChain{b}{\bullet}}\to\cA_{A_\bullet}$ over $\Delta^{\op}$ satisfying $\Phi_{A_\bullet}\simeq\otimes_{\cA,\Delta^{\op}}\circ(\Phi_{\UChain{a}{\bullet}},\Phi_{\UChain{b}{\bullet}})$.
Straightening over $\Delta^{\op}$ (\lk{construction.9.3.5}{Construction\nobreakspace 9.3.5\null }) yields the identification
\[
  \chi_{A_\bullet}\simeq\mu_{\UChain{a}{\bullet},\UChain{b}{\bullet}}\circ\bigl(\chi_{\UChain{a}{\bullet}},\chi_{\UChain{b}{\bullet}}\bigr)
  \qquad\text{in }\Fun(\Delta,\CatInf).
\]
View $\mu$ as a functor $(\Free_a\times\Free_b)^{\op}\to\Fun([1],\CatInf)$.
Its action on the mapping spaces
\[
  \begin{aligned}
    &\Map_{(\Free_a\times\Free_b)^{\op}}\bigl((\UChain{a}{\bullet},\UChain{b}{\bullet}),(c_a,c_b)\bigr)\\
    &\qquad\simeq\Map(c_a,\UChain{a}{\bullet})\times\Map(c_b,\UChain{b}{\bullet})
  \end{aligned}
\]
gives a homotopy in $\Fun(\Delta^{\op},\Spa)$ between $(\mu_{\UChain{a}{\bullet},\UChain{b}{\bullet}})^*\circ\Mol\circ(-\otimes-)$ and $(\mu_{c_a,c_b})_*\circ(\Mol\times\Mol)$ as maps
\begin{equations*}[rL]
  &\Map(c_a,\UChain{a}{\bullet})\times\Map(c_b,\UChain{b}{\bullet})\\
  &\qquad\longrightarrow\Fun\bigl(\Mol(\UChain{a}{\bullet})\times\Mol(\UChain{b}{\bullet}),\Mol(c_a\otimes c_b)\bigr)^{\simeq}.
\end{equations*}
As maps $\Map(c_a\otimes c_b,A_\bullet)\to\Fun(\Mol(A_\bullet),\Mol_{a+b})^{\simeq}$ in $\Fun(\Delta^{\op},\Spa)$, functoriality of $\Mol$ gives $\Mol\circ t_{a,b}^*\simeq(t_{a,b}^!)_*\circ\Mol$, and we have $t_{a,b}^!\circ\mu_{c_a,c_b}\simeq\otimes$.
Postcomposing with $(t_{a,b}^!)_*$ and with $(\chi_{\UChain{a}{\bullet}},\chi_{\UChain{b}{\bullet}})^*$ therefore yields the homotopy in $\Fun(\Delta^{\op},\Spa)$
\[
  \sigma_{A_\bullet,c_{a+b}}\circ t_{a,b}^*\circ(-\otimes-)
  \simeq
  \Fun([\bullet],\otimes)^{\simeq}\circ\bigl(\sigma_{\UChain{a}{\bullet},c_a}\times\sigma_{\UChain{b}{\bullet},c_b}\bigr).
\]
Finally, $\theta^{(a+b)}\circ(\Psi_{A_\bullet})_*\simeq\sigma_{A_\bullet}$ by \lk{section*.1155}{Corollary\nobreakspace 9.3.7\null \nobreakspace\textup{{\textup  {(i)}}\null }}, and for each $m\in\{a,b\}$ terminality of $\UChain{m}{\bullet}$ (\lk{corollary.9.3.11}{Corollary\nobreakspace 9.3.11\null }) gives $\Psi_{\UChain{m}{\bullet}}\simeq\id_{\UChain{m}{\bullet}}$, whence $\sigma_{\UChain{m}{\bullet}}\simeq\theta^{(m)}\circ(\Psi_{\UChain{m}{\bullet}})_*\simeq\theta^{(m)}$.
Evaluating at $c_a$, $c_b$, and $c_{a+b}$ establishes the commutativity of the square.
\end{proof}

\endgroup 
\begingroup 
\nn{}

\chapter{Univalent completion}\label{chap:unival}

A Segal presheaf $F\in\Seg(\Mol_n^+)$ corresponds to a flagged $(\infty,n)$-category $\Flag(F)$, and its univalent completion $\Luniv F$ is the top level of this flag (\lk{theorem.5.3.28}{Theorem\nobreakspace 5.3.28\null }).
The value of $\Luniv F$ at a molecule $X$ is therefore a colimit over all flags with top level~$X$ (\lk{proposition.10.1.7}{Proposition\nobreakspace 10.1.7\null }).
A \emph{localization presentation} of $X$ is a morphism of molecules $r\colon A\actto X$ that exhibits $X$ as the localization $A[S^{-1}]$ at a set $S$ of positive-dimensional generators of~$A$ (\lk{definition.10.3.1}{Definition\nobreakspace 10.3.1\null }).
The Localization Formula shows that localization presentations suffice to compute the completion (\lk{theorem.10.7.3}{Theorem\nobreakspace 10.7.3\null }): if the generator spaces of $X$ are discrete, and in particular if $X\in\Theta_n$, then
\[
  (\Luniv F)(X)\;\simeq\;\colim_{(r\colon A\actto X,\,S)\,\in\,\Res_{\mathrm{loc}}(X)^{\op}}F(A)_{S\textup{-inv}},
\]
where $F(A)_{S\textup{-inv}}\subseteq F(A)$ is the space of elements that send every generator in $S$ to an invertible cell of $F$.
Countably many localization presentations already compute this colimit (\lk{corollary.10.7.5}{Corollary\nobreakspace 10.7.5\null }).

Throughout this chapter, $S$ denotes a set of inverted generators or a family of cells to be inverted, $\mathbb S^r$ denotes the $r$-sphere, with $\mathbb S^{-1}:=\varnothing$, and $\Gamma$ denotes a path component of a generator space.
We write $A$ for both an $n$-molecule and its underlying category.

This chapter relies on \lk{section.A.1}{Section\nobreakspace A.1\null } and \lk{section.A.3}{Section\nobreakspace A.3\null } of the literature appendix.

\section{Flagged higher categories and resolution by roofs}\label{sec:unival-flagged-roofs}

We work in the $\infty$-category $\fCatn{n}$ of flagged $(\infty,n)$-categories of Ayala--Francis \cite[{Definition~0.12 and Theorem~0.26}]{AF18}.
By the Flagged--Segal Equivalence (\lk{theorem.5.3.28}{Theorem\nobreakspace 5.3.28\null }), univalent completion is evaluation $\ev_n$ at the top level.
The canonical flag functor embeds $\Catn{n}$ in $\fCatn{n}$ as a reflective subcategory with reflector $\ev_n$.
This reflector does not preserve all pullbacks (\lk{remark.10.1.2}{Remark\nobreakspace 10.1.2\null }).
It preserves pullbacks of its units (\lk{proposition.10.1.1}{Proposition\nobreakspace 10.1.1\null }), and this suffices to compute it as a colimit over roofs (\lk{proposition.10.1.7}{Proposition\nobreakspace 10.1.7\null }).

\begin{proposition}[Pullback stability of canonical flag units]
\label{prop:unival-stable-units}
Let $\ev_n\dashv(-)_{\leq\bullet}$ be the canonical flag localization (\lk{lemma.2.4.4}{Lemma\nobreakspace 2.4.4\null }).
For every flag $C_\bullet\in\fCatn{n}$ and every functor $f\colon T\to C_n$ in $\Catn{n}$, the pullback $P_\bullet:=C_\bullet\times_{(C_n)_{\leq\bullet}}T_{\leq\bullet}$ of the unit $C_\bullet\to(C_n)_{\leq\bullet}$ along $f_{\leq\bullet}$ exists in $\fCatn{n}$ and is computed levelwise by $P_i=C_i\times_{(C_n)_{\leq i}}T_{\leq i}$.
Its projection $P_\bullet\to T_{\leq\bullet}$ is an $\ev_n$-equivalence.
\end{proposition}
\begin{proof}[prf:unival-stable-units]
Form the pullback $P_\bullet:=C_\bullet\times_{(C_n)_{\leq\bullet}}T_{\leq\bullet}$ in $\Fun([n],\Catn{n})$.
It is computed pointwise as $P_i=C_i\times_{(C_n)_{\leq i}}T_{\leq i}\in\Catn{i}$ (duals of \cite[{Corollary~7.1.10.2, \href{https://kerodon.net/tag/06AQ}{Tag\nobreakspace 06AQ}}]{Lur18} and \cite[{Proposition~7.1.8.2, \href{https://kerodon.net/tag/05QG}{Tag\nobreakspace 05QG}}]{Lur18}, \lk{section*.54}{Proposition\nobreakspace 1.1.24\null \nobreakspace\textup{{\textup  {(i)}}\null }}).
Let $0\leq i\leq j\leq n$.
Since $(-)_{\leq i}$ preserves limits and $((-)_{\leq j})_{\leq i}\simeq(-)_{\leq i}$ (\lk{section*.54}{Proposition\nobreakspace 1.1.24\null \nobreakspace\textup{{\textup  {(i)}}\null }}), we have $(P_j)_{\leq i}\simeq(C_j)_{\leq i}\times_{(C_n)_{\leq i}}T_{\leq i}$.
By pullback pasting (\cite[{Proposition~7.6.2.40, \href{https://kerodon.net/tag/03FZ}{Tag\nobreakspace 03FZ}}]{Lur18}), the functor $P_i\to(P_j)_{\leq i}$ is a pullback of the $i$-connective functor $C_i\to(C_j)_{\leq i}$ (\lk{section*.514}{Lemma\nobreakspace 5.3.25\null \nobreakspace\textup{{\textup  {(ii)}}\null }}).
By \lk{lemma.5.3.25}{Lemma\nobreakspace 5.3.25\null }\lk{section*.513}{\textup{{\textup  {(i)}}\null }}--\lk{section*.514}{\textup{{\textup  {(ii)}}\null }}, $P_i\to P_j$ is $i$-connective.
Hence $P_\bullet\in\fCatn{n}$, and $P_n=C_n\times_{C_n}T\simeq T$.
\end{proof}

\begin{remark}[Pullbacks of flags]
\label{rem:unival-bg-example}
For $n=0$, a flag is a space and $\ev_0$ is the identity.
For $n\geq1$, pullbacks in $\fCatn{n}$ are in general neither computed levelwise nor preserved by $\ev_n$.
To see this, write $(K\to K')$ for the flag with level $K$ in degree $0$ and level $K'$ in every positive degree, where $K\to K'$ is a map of spaces that is surjective on $\pi_0$.
\begin{enumerate}[label=\textup{(\alph*)}]
  \item Let $G$ be a nontrivial discrete group.
  The levelwise self-pullback of $(c_0\to c_0)\to(c_0\to BG)$ is $(c_0\to G)$, because $c_0\times_{BG}c_0\simeq G$.
  This diagram fails $0$-connectivity, and the pullback in $\fCatn{n}$ is $(c_0\to c_0)$.
  \item The two points of $\{-,+\}$ define maps $(c_0\to c_0)\to(\{-,+\}\to c_0)$.
  Their pullback in $\fCatn{n}$ is empty, whereas the pullback of their top levels is $c_0\times_{c_0}c_0\simeq c_0$.
\end{enumerate}
\end{remark}

\begin{definition}[Resolution indices]
\label{def:unival-roof-index}
\leavevmode
\begin{enumerate}[label=\textup{(\arabic*)}]
  \item\ilb{item:unival-roof-index-reflective-localization} Let $\mathcal M$ be a locally small $\infty$-category, let $L\colon\mathcal M\rightleftarrows\mathcal M_{\mathrm{loc}}\colon\iota$ be a reflective localization, and let $T\in\mathcal M_{\mathrm{loc}}$.
  The \emph{resolution index} $\Res_L(T)\hookrightarrow\mathcal M_{/T}$ is the full subcategory spanned by the $L$-equivalences $\nu\colon N\to T$, whose objects $(N,\nu)$ we call \emph{roofs}.
  \item\ilb{item:unival-roof-index-univalent-completion} For $n\geq0$ and $T\in\Catn{n}$, set $\Res_{\Luniv}(T):=\Res_{\ev_n}(T_{\leq\bullet})$ for the reflective localization $\ev_n\dashv(-)_{\leq\bullet}$ of \lk{lemma.2.4.4}{Lemma\nobreakspace 2.4.4\null }.
  Its objects are the flags $R\in\fCatn{n}$ with a map $\nu\colon R\to T_{\leq\bullet}$ such that $\nu_n\colon R_n\xrightarrow{\simeq}T$ is an equivalence.
\end{enumerate}
\end{definition}

\begin{lemma}[Roof colimits for reflective localizations]
\label{lem:unival-roof-colimit}
Let $L\colon\mathcal M\rightleftarrows\mathcal M_{\mathrm{loc}}\colon\iota$ and $T\in\mathcal M_{\mathrm{loc}}$ be as in \lk{section*.1168}{Definition\nobreakspace 10.1.3\null \nobreakspace\textup{{\textup  {(1)}}\null }}, and let $F\in\mathcal M$ with unit $\eta_F\colon F\to LF$.
Assume that $\Res_L(T)$ is small in $\mathcal U_1$ (\lk{convention.1.1.1}{Convention\nobreakspace 1.1.1\null }), and that for every $f\colon T\to LF$, the pullback $P_f:=T\times_{LF}F$ exists in $\mathcal M$ and its projection $P_f\to T$ is an $L$-equivalence.
For $(N,\nu)\in\Res_L(T)$, let $\Map_{\mathcal M}(N,F)\to\Map_{\mathcal M}(T,LF)$ be the composite of $(\eta_F)_*$ with the inverse of the equivalence $\nu^*\colon\Map_{\mathcal M}(T,LF)\xrightarrow{\simeq}\Map_{\mathcal M}(N,LF)$.
These maps induce an equivalence, natural in $F$,
\[
  \colim_{(N\xrightarrow{\nu}T)\in\Res_L(T)^{\op}}\Map_{\mathcal M}(N,F)
  \xrightarrow{\;\simeq\;}
  \Map_{\mathcal M}(T,LF).
\]
\end{lemma}
\begin{proof}[prf:unival-roof-colimit]
Pass to the universe $\mathcal U_1$ of \lk{convention.1.1.1}{Convention\nobreakspace 1.1.1\null }, in which $\Res_L(T)$ is small.
Let $\mathcal R(T,F):=\Res_L(T)\times_{\mathcal M}\mathcal M_{/F}\to\Res_L(T)$ be the right fibration classifying $\Map_{\mathcal M}(-,F)$.
Then $\abs{\mathcal R(T,F)}\simeq\colim_{\Res_L(T)^{\op}}\Map_{\mathcal M}(N,F)$ naturally in $F$ (\lk{section*.3057}{Proposition\nobreakspace A.1.9\null \nobreakspace\textup{{\textup  {(ii)}}\null }}).
Form the composite
\[
  q\colon\mathcal R(T,F)
  \xrightarrow{\;\id\times(\eta_F)_*\;}
  \Res_L(T)\mathop{\times}_{\mathcal M}\mathcal M_{/LF}
  \xleftarrow{\;\simeq\;}
  \Res_L(T)\times\Map_{\mathcal M}(T,LF)
  \xrightarrow{\;\pr_2\;}
  \Map_{\mathcal M}(T,LF).
\]
The middle map $((N,\nu),f)\mapsto(N,\nu,f\circ\nu)$ is a fibrewise equivalence of right fibrations over $\Res_L(T)$, because $LF$ is local and $\nu$ is an $L$-equivalence.
It is therefore an equivalence (\cite[{Theorem~5.1.6.1, \href{https://kerodon.net/tag/023M}{Tag\nobreakspace 023M}}]{Lur18}).
For each $f\colon T\to LF$, the pullback roof $r(f):=(T\xleftarrow{\pi_T}P_f\xrightarrow{\pi_F}F)$ satisfies
\[
  \Map_{\mathcal R(T,F)}\bigl((\nu,g),r(f)\bigr)
  \;\simeq\;
  \operatorname{Path}_{\Map(N,LF)}(\eta_F g,f\nu)
  \xleftarrow{\;\simeq\;}
  \operatorname{Path}_{\Map(T,LF)}\bigl(q(\nu,g),f\bigr),
\]
so \cite[{dual of Corollary~6.2.6.2, \href{https://kerodon.net/tag/02J9}{Tag\nobreakspace 02J9}}]{Lur18} supplies a right adjoint $r$ to $q$ with $q\circ r\simeq\id$.
Since groupoid completion preserves finite products, $q\dashv r$ induces an equivalence $\abs{q}\colon\abs{\mathcal R(T,F)}\xrightarrow{\simeq}\Map_{\mathcal M}(T,LF)$.
\end{proof}

We apply this lemma to Segal presheaves on $\Mol_n^+$, which the nerve theorems identify with flagged categories.

\begin{notation}[Flags of Segal presheaves on molecules]
\label{not:unival-flag-molecules}
Let $n\geq0$.
We also write $\Flag\colon\Seg(\Mol_n^+)\xrightarrow{\simeq}\fCatn{n}$ for the composite of the Flagged--Segal Equivalence (\lk{theorem.5.3.28}{Theorem\nobreakspace 5.3.28\null }) with the equivalences
\[
  \Seg(\Mol_n^+)\xleftarrow[\;\rho_n^*\;]{\;\simeq\;}\Seg(\underline{\Mol}_n)\xrightarrow[\;j_\Theta^*\;]{\;\simeq\;}\Seg(\Theta_n)
\]
of \lk{theorem.7.4.7}{Theorem\nobreakspace 7.4.7\null } and \lk{section*.526}{Theorem\nobreakspace 5.4.1\null \nobreakspace\textup{{\textup  {(ii)}}\null }}, and we write $\Luniv:=\ev_n\circ\Flag\colon\Seg(\Mol_n^+)\to\Catn{n}$.
For $C\in\Catn{n}$ and $X\in\Mol_n$, we write $C(X):=\Map_{\Catn{n}}(X,C)$.
\end{notation}

\begin{lemma}[Elements of a Segal presheaf are maps of flags]
\label{lem:unival-flag-evaluation}
Let $n\geq0$ and $F\in\Seg(\Mol_n^+)$.
For $A\in\Mol_n^+$, there is an equivalence, natural in $A$ and $F$,
\[
  F(A)\;\simeq\;\Map_{\fCatn{n}}\bigl(A_{\leq\bullet},\Flag(F)\bigr).
\]
Under this equivalence, the unit $F(A)\to(\Luniv F)(A)$ of univalent completion is evaluation at level~$n$.
\end{lemma}
\begin{proof}[prf:unival-flag-evaluation]
Let $H\in\Seg(\underline{\Mol}_n)$ correspond to $F$, so that $F\simeq H\circ\rho_n$ (\lk{theorem.7.4.7}{Theorem\nobreakspace 7.4.7\null }).
The presheaf on $\underline{\Mol}_n$ represented by $A$ is the nerve of the category $A$, so it is Segal and restricts to $N_{\Theta_n}(A)$ on $\Theta_n$ (\lk{section*.527}{Theorem\nobreakspace 5.4.1\null \nobreakspace\textup{{\textup  {(iii)}}\null }}).
By the Yoneda lemma, \lk{section*.526}{Theorem\nobreakspace 5.4.1\null \nobreakspace\textup{{\textup  {(ii)}}\null }}, and \lk{section*.522}{Theorem\nobreakspace 5.3.28\null \nobreakspace\textup{{\textup  {(iii)}}\null }}, we obtain natural equivalences
\[
  F(A)\;\simeq\;H(A)\;\simeq\;\Map_{\Seg(\Theta_n)}\bigl(N_{\Theta_n}(A),j_\Theta^*H\bigr)\;\simeq\;\Map_{\fCatn{n}}\bigl(A_{\leq\bullet},\Flag(F)\bigr).
\]
By \lk{section*.522}{Theorem\nobreakspace 5.3.28\null \nobreakspace\textup{{\textup  {(iii)}}\null }}, $\Flag$ carries the nerve embedding of $\Catn{n}$ to the functor $(-)_{\leq\bullet}$.
Hence it carries the unit of univalent completion to the unit $\Flag(F)\to(\Luniv F)_{\leq\bullet}$ of the adjunction $\ev_n\dashv(-)_{\leq\bullet}$ (\lk{section*.163}{Lemma\nobreakspace 2.4.4\null \nobreakspace\textup{{\textup  {(ii)}}\null }}).
Composition with this unit, followed by the adjunction equivalence
\[
  \Map_{\fCatn{n}}\bigl(A_{\leq\bullet},(\Luniv F)_{\leq\bullet}\bigr)\simeq\Map_{\Catn{n}}(A,\Luniv F),
\]
is evaluation at level~$n$.
\end{proof}

\begin{proposition}[Fixed-target resolution by roofs]
\label{prop:unival-roof-resolution}
Let $n\geq0$, let $X\in\Mol_n$, and let $F\in\Seg(\Mol_n^+)$.
Sending a map of flags $\varphi\colon R\to\Flag(F)$ on a roof $(R,\nu)\in\Res_{\Luniv}(X)$ (\lk{section*.1169}{Definition\nobreakspace 10.1.3\null \nobreakspace\textup{{\textup  {(2)}}\null }}) to the functor $\varphi_n\circ\nu_n^{-1}\colon X\to\Luniv F$ induces an equivalence, natural in $F$,
\[
  \colim_{(R,\nu)\in\Res_{\Luniv}(X)^{\op}}\Map_{\fCatn{n}}\bigl(R,\Flag(F)\bigr)
  \xrightarrow{\;\simeq\;}
  (\Luniv F)(X).
\]
\end{proposition}
\begin{proof}[prf:unival-roof-resolution]
The $\infty$-category $\fCatn{n}$ is locally small because $\Catn{n}$ is presentable (\lk{theorem.A.3.6}{Theorem\nobreakspace A.3.6\null }), and $\Res_{\Luniv}(X)$ is small in $\mathcal U_1$ (\lk{convention.1.1.1}{Convention\nobreakspace 1.1.1\null }).
By \lk{proposition.10.1.1}{Proposition\nobreakspace 10.1.1\null }, \lk{lemma.10.1.4}{Lemma\nobreakspace 10.1.4\null } applies to the localization $\ev_n\dashv(-)_{\leq\bullet}$ with $T=X_{\leq\bullet}$, and identifies the colimit with
\[
  \Map_{\fCatn{n}}\bigl(X_{\leq\bullet},(\ev_n\Flag(F))_{\leq\bullet}\bigr)
  \;\simeq\;
  \Map_{\Catn{n}}(X,\Luniv F)
  \;=\;(\Luniv F)(X)
\]
(\lk{lemma.2.4.4}{Lemma\nobreakspace 2.4.4\null }, \lk{notation.10.1.5}{Notation\nobreakspace 10.1.5\null }).
\end{proof}

\section{Inverting generators}\label{sec:unival-inverting-generators}

Localizing an $(\infty,j)$-category $C$ at a family $S$ of cells forces these cells to become invertible (\lk{definition.10.2.2}{Definition\nobreakspace 10.2.2\null }, \lk{lemma.10.2.3}{Lemma\nobreakspace 10.2.3\null }).
For an $n$-molecule $A$ and a set $S$ of its positive-dimensional generators, the localizations $A_{\leq j}[S_{\leq j}^{-1}]$ of the truncations of $A$ form a flag $P_{A,S}$ (\lk{notation.10.2.7}{Notation\nobreakspace 10.2.7\null }).
This flag corepresents the functor that sends a Segal presheaf $F$ to the space $F(A)_{S\textup{-inv}}$ of elements of $F(A)$ that invert $S$ (\lk{proposition.10.2.10}{Proposition\nobreakspace 10.2.10\null }).

\begin{definition}[Invertible cells]
\label{def:unival-invertible-cell}
Let $1\leq i\leq j$ and $C\in\Catn{j}$.
An $i$-cell $x\in\Map(c_i,C)$ is \emph{invertible} if it lies in the image of the monomorphism $\walkingid^*\colon\Map(c_{i-1},C)\to\Map(c_i,C)$ (\lk{section*.60}{Proposition\nobreakspace 1.1.28\null \nobreakspace\textup{{\textup  {(i)}}\null }}).
\end{definition}

\begin{definition}[Localization at cells]
\label{def:unival-localization}
Let $j\geq0$ and $C\in\Catn{j}$, and let $S=(S_i\to\Map(c_i,C))_{1\leq i\leq j}$ be a family of positive-dimensional cells of $C$ indexed by spaces $S_i$.
The \emph{localization} of $C$ at $S$ is the pushout in $\Catn{j}$
\[
  C[S^{-1}]
  \;:=\;
  C\mathop{\amalg}_{\coprod_{i=1}^j (S_i\times c_i)}\coprod_{i=1}^j(S_i\times c_{i-1})
\]
formed along $\coprod_{i=1}^j(S_i\times\walkingid)$.
If $C$ is free, we regard a set $S$ of path components of $\coprod_{i=1}^j\Gen_i(C)$ as the family with $S_i\subseteq\Gen_i(C)$ the union of its elements of degree $i$, mapping to $\Map(c_i,C)$ by the generator map $\gamma$ (\lk{definition.2.1.8}{Definition\nobreakspace 2.1.8\null }).
\end{definition}

The inclusions $\Catn{j}\hookrightarrow\Catn{n}$ preserve colimits, globes, and the functors $\walkingid$ (\lk{section*.70}{Lemma\nobreakspace 1.1.29\null \nobreakspace\textup{{\textup  {(i)}}\null }}, \lk{section*.71}{Lemma\nobreakspace 1.1.29\null \nobreakspace\textup{{\textup  {(ii)}}\null }}), so $C[S^{-1}]$ does not depend on the dimension in which it is formed.

\begin{lemma}[Universal property of localization at cells]
\label{lem:unival-localization-universal}
Let $j\geq0$, let $C\in\Catn{j}$, and let $S$ be a family of positive-dimensional cells of $C$ (\lk{definition.10.2.2}{Definition\nobreakspace 10.2.2\null }).
\begin{enumerate}[label=\textup{(\roman*)}]
  \item\ilb{item:unival-localization-universal-mapping} For every $\mathcal D\in\Catn{j}$, restriction $\Map(C[S^{-1}],\mathcal D)\to\Map(C,\mathcal D)$ is a monomorphism onto the union of the path components of functors that carry every cell of $S$ to an invertible cell (\lk{definition.10.2.1}{Definition\nobreakspace 10.2.1\null }).
  \item\ilb{item:unival-localization-universal-composition} Let $S'$ be a family of positive-dimensional cells of $C$.
  If every cell of $S$ lies in the path component of a cell of $S'$, then the canonical functor $C[(S')^{-1}]\xrightarrow{\simeq}C[S^{-1}][(S')^{-1}]$ is an equivalence, where $S'$ also denotes its image in $C[S^{-1}]$.
\end{enumerate}
\end{lemma}
\begin{proof}[prf:unival-localization-universal]
\emph{Assertion~\lk{section*.1173}{\textup{{\textup  {(i)}}\null }}.}
Fix $\mathcal D\in\Catn{j}$.
Mapping out of the pushout of \lk{definition.10.2.2}{Definition\nobreakspace 10.2.2\null } yields the equivalence
\[
  \Map\bigl(C[S^{-1}],\mathcal D\bigr)
  \;\simeq\;
  \Map(C,\mathcal D)
  \mathop{\times}_{\prod_{i=1}^j\Map(S_i,\Map(c_i,\mathcal D))}
  \prod_{i=1}^j\Map\bigl(S_i,\Map(c_{i-1},\mathcal D)\bigr).
\]
For every $1\leq i\leq j$, the map $\walkingid^*\colon\Map(c_{i-1},\mathcal D)\to\Map(c_i,\mathcal D)$ is a monomorphism (\lk{section*.60}{Proposition\nobreakspace 1.1.28\null \nobreakspace\textup{{\textup  {(i)}}\null }}), and hence so is the induced map on $\Map(S_i,-)$.
Monomorphisms are stable under base change, so restriction is a monomorphism onto the union of the path components of functors that send every cell of $S$ into the image of $\walkingid^*$, that is, to an invertible cell (\lk{definition.10.2.1}{Definition\nobreakspace 10.2.1\null }).

\emph{Assertion~\lk{section*.1174}{\textup{{\textup  {(ii)}}\null }}.}
Invertibility of a cell depends only on its path component.
Hence, for every $\mathcal D\in\Catn{j}$, both $C[(S')^{-1}]$ and $C[S^{-1}][(S')^{-1}]$ corepresent the same union of path components of $\Map(C,\mathcal D)$ by~\lk{section*.1173}{\textup{{\textup  {(i)}}\null }}, and the Yoneda lemma identifies them.
\end{proof}

For $j=1$, \lk{section*.1173}{Lemma\nobreakspace 10.2.3\null \nobreakspace\textup{{\textup  {(i)}}\null }} is the universal property of Dwyer--Kan localization.

\begin{lemma}[Localization distributes over pushouts]
\label{lem:unival-localization-pushout}
Let $j\geq0$, let $X\leftarrow B\to Y$ be functors in $\Catn{j}$ with pushout $P:=X\amalg_B Y$, and let $S_X$, $S_B$, and $S_Y$ be families of positive-dimensional cells of $X$, $B$, and $Y$.
Suppose that every cell of $S_B$ maps into the path component of a cell of $S_X$ in $X$ and into the path component of a cell of $S_Y$ in $Y$.
Let $S_P$ be the family of cells of $P$ given by $S_X$ and $S_Y$.
Then the canonical functor is an equivalence
\[
  X\bigl[S_X^{-1}\bigr]\mathop{\amalg}_{B[S_B^{-1}]}Y\bigl[S_Y^{-1}\bigr]\xrightarrow{\;\simeq\;}P\bigl[S_P^{-1}\bigr].
\]
\end{lemma}
\begin{proof}[prf:unival-localization-pushout]
Fix $\mathcal D\in\Catn{j}$, and for each $Z\in\{X,B,Y,P\}$ write $\Map_{S_Z}(Z,\mathcal D)\subseteq\Map(Z,\mathcal D)$ for the image described in \lk{section*.1173}{Lemma\nobreakspace 10.2.3\null \nobreakspace\textup{{\textup  {(i)}}\null }}.
A functor out of $P$ inverts $S_P$ if and only if its restrictions to $X$ and $Y$ invert $S_X$ and $S_Y$.
Since $\Map(P,\mathcal D)\simeq\Map(X,\mathcal D)\times_{\Map(B,\mathcal D)}\Map(Y,\mathcal D)$, we obtain
\[
  \Map_{S_P}(P,\mathcal D)
  \;\simeq\;
  \Map_{S_X}(X,\mathcal D)\mathop{\times}_{\Map(B,\mathcal D)}\Map_{S_Y}(Y,\mathcal D).
\]
Invertibility of a cell depends only on its path component, so the hypothesis on $S_B$ shows that both factors map into the monomorphic subspace $\Map_{S_B}(B,\mathcal D)\hookrightarrow\Map(B,\mathcal D)$.
The fibre product over $\Map(B,\mathcal D)$ therefore agrees with the fibre product over $\Map_{S_B}(B,\mathcal D)$.
By \lk{section*.1173}{Lemma\nobreakspace 10.2.3\null \nobreakspace\textup{{\textup  {(i)}}\null }}, the latter is $\Map(X[S_X^{-1}]\amalg_{B[S_B^{-1}]}Y[S_Y^{-1}],\mathcal D)$ naturally in $\mathcal D$, and the Yoneda lemma yields the equivalence.
\end{proof}

\begin{lemma}[Inverting every generator]
\label{lem:unival-localization-groupoid}
Let $n\geq0$, let $A\in\Free_n$, and let $S$ be a family of positive-dimensional cells of $A$ such that every positive-dimensional generator of $A$ becomes invertible in $A[S^{-1}]$.
Then the canonical functor is an equivalence $A[S^{-1}]\xrightarrow{\simeq}\abs{A}$.
If $A$ is the underlying category of an $n$-molecule, then $A[S^{-1}]\simeq c_0$.
\end{lemma}
\begin{proof}[prf:unival-localization-groupoid]
Fix $\mathcal D\in\Catn{n}$, and let $u\colon\mathcal D_{\leq0}\to\mathcal D$ be the truncation counit, which is a monomorphism (\lk{section*.73}{Lemma\nobreakspace 1.1.29\null \nobreakspace\textup{{\textup  {(iv)}}\null }}).
Restriction along $A\to\abs{A}$ identifies $\Map(\abs{A},\mathcal D)$ with $\Map(A,\mathcal D_{\leq0})$ (\lk{section*.54}{Proposition\nobreakspace 1.1.24\null \nobreakspace\textup{{\textup  {(i)}}\null }}, \lk{notation.1.1.31}{Notation\nobreakspace 1.1.31\null }), which is the union of the path components of functors $A\to\mathcal D$ that factor through~$u$.
By \lk{section*.1173}{Lemma\nobreakspace 10.2.3\null \nobreakspace\textup{{\textup  {(i)}}\null }} and the Yoneda lemma, it suffices to show that a functor $f\colon A\to\mathcal D$ inverts $S$ if and only if it factors through~$u$.

Every positive-dimensional cell of a space is invertible (\lk{section*.61}{Proposition\nobreakspace 1.1.28\null \nobreakspace\textup{{\textup  {(ii)}}\null }}), so a functor that factors through $u$ inverts $S$.
Conversely, suppose that $f$ inverts $S$.
Then $f$ factors through $A[S^{-1}]$ and inverts every positive-dimensional generator of $A$.
We show by induction on $0\leq i\leq n$ that $f|_{A_{\leq i}}$ factors through~$u$.
For $i=0$, this holds because $A_{\leq0}$ is a space (\lk{section*.72}{Lemma\nobreakspace 1.1.29\null \nobreakspace\textup{{\textup  {(iii)}}\null }}).
Let $i\geq1$, put $E:=\Gen_i(A)$, and recall that $A_{\leq i}\simeq A_{\leq i-1}\amalg_{E\times\partial c_i}(E\times c_i)$ (\lk{corollary.2.4.1}{Corollary\nobreakspace 2.4.1\null }, \lk{definition.2.1.2}{Definition\nobreakspace 2.1.2\null }).
For $e\in E$, the $i$-cell $f(\gamma(e))$ is invertible, so it is $y\circ\walkingid$ for some $y\colon c_{i-1}\to\mathcal D$.
Precomposing with $\sigma_{i-1}^-$ identifies $y$ with the source face of $f(\gamma(e))$ (\lk{section*.64}{Proposition\nobreakspace 1.1.28\null \nobreakspace\textup{{\textup  {(iii)}}\null }\nobreakspace\textup{{\textup  {(b)}}\null }}), which factors through $u$ by the induction hypothesis.
Hence $f(\gamma(e))$ factors through~$u$ for every $e\in E$.
Since $u$ is a monomorphism, the factorizations on $A_{\leq i-1}$ and on $E\times c_i$ agree on $E\times\partial c_i$, and $f|_{A_{\leq i}}$ factors through~$u$.
This completes the induction.

The last assertion holds because $\abs{A}\simeq\ast$ for every molecule $A$ (\lk{section*.326}{Proposition\nobreakspace 3.5.1\null \nobreakspace\textup{{\textup  {(ii)}}\null }}).
\end{proof}

\begin{lemma}[Connectivity of globular boundaries and identity collapses]
\label{lem:unival-globe-connectivity}
Let $0\leq i<k\leq n$.
The boundary inclusion $\partial c_k\to c_k$ and the functor $\walkingid\colon c_k\to c_{k-1}$ are $i$-connective (\lk{definition.2.4.2}{Definition\nobreakspace 2.4.2\null }).
\end{lemma}
\begin{proof}[prf:unival-globe-connectivity]
The globe $c_k$ is free with a single $k$-generator, and $\partial c_k\to c_k$ is its $(k-1)$-truncation counit (\lk{lemma.2.1.9}{Lemma\nobreakspace 2.1.9\null }, \lk{corollary.2.4.1}{Corollary\nobreakspace 2.4.1\null }).
It is therefore $(k-1)$-connective by \lk{section*.514}{Lemma\nobreakspace 5.3.25\null \nobreakspace\textup{{\textup  {(ii)}}\null }}, and hence $i$-connective.

The functor $\sigma_{k-1}^-\colon c_{k-1}\to c_k$ is a section of $\walkingid$ (\lk{section*.64}{Proposition\nobreakspace 1.1.28\null \nobreakspace\textup{{\textup  {(iii)}}\null }\nobreakspace\textup{{\textup  {(b)}}\null }}) and comes from a map of computads that is an equivalence in degrees at most $k-2$ (\lk{lemma.2.1.9}{Lemma\nobreakspace 2.1.9\null }).
For $0\leq j\leq i$, the sphere $\partial c_j$ is empty or has dimension at most $k-2$, so $\walkingid_*\colon\Map(\partial c_j,c_k)\to\Map(\partial c_j,c_{k-1})$ is an equivalence (\lk{section*.72}{Lemma\nobreakspace 1.1.29\null \nobreakspace\textup{{\textup  {(iii)}}\null }}).
The target of $\Lift_j(\walkingid)$ is therefore $\Map(c_j,c_{k-1})$, and composition with $\sigma_{k-1}^-$ is a section of $\Lift_j(\walkingid)$.
\end{proof}

\needspace{8\baselineskip}
\begin{notation}[Flags of localized molecules]
\label{not:unival-presentation-flag}
Let $A\in\Mol_n$, and let $S=\coprod_{k=1}^nS_k\subseteq\pi_0\Gen_{>0}(A)$ be a set of \emph{inverted generators}, where $S_k\subseteq\pi_0\Gen_k(A)$.
For $0\leq j\leq n$, write $S_{\leq j}\subseteq S$ for the subset of elements of degree at most~$j$.
For $1\leq k\leq n$ and $D\in\Catn{k}$, write $D_{[k,n]}\in\Fun([n],\Catn{n})$ for the diagram that is empty in levels below $k$ and constant with value $D$ from level $k$ on.
We write $P_{A,S}$ for the pushout in $\Fun([n],\Catn{n})$
\[
  P_{A,S}:=A_{\leq\bullet}\mathop{\amalg}_{\coprod_{k=1}^n(S_k\times(c_k)_{[k,n]})}\coprod_{k=1}^n\bigl(S_k\times(c_{k-1})_{[k,n]}\bigr),
\]
formed along $\walkingid$ and the generator maps $S_k\to\Map(c_k,A_{\leq k})$ (\lk{definition.10.2.2}{Definition\nobreakspace 10.2.2\null }).
\end{notation}

\begin{lemma}[Levels of the flag of a localized molecule]
\label{lem:unival-presentation-flag-levels}
Let $A\in\Mol_n$ and $S\subseteq\pi_0\Gen_{>0}(A)$.
Then $P_{A,S}$ is a flagged $(\infty,n)$-category (\lk{definition.2.4.3}{Definition\nobreakspace 2.4.3\null }) with levels
\[
  (P_{A,S})_j\;\simeq\;A_{\leq j}\bigl[S_{\leq j}^{-1}\bigr]\in\Catn{j}\qquad(0\leq j\leq n).
\]
\end{lemma}
\begin{proof}[prf:unival-presentation-flag-levels]
Pushouts in $\Fun([n],\Catn{n})$ are computed pointwise, and level $j$ of the pushout of \lk{notation.10.2.7}{Notation\nobreakspace 10.2.7\null } is the pushout defining $A_{\leq j}[S_{\leq j}^{-1}]$ (\lk{definition.10.2.2}{Definition\nobreakspace 10.2.2\null }).
For $0\leq i\leq j\leq n$, the structural functor is the composite
\[
  A_{\leq i}\bigl[S_{\leq i}^{-1}\bigr]\longrightarrow A_{\leq j}\bigl[S_{\leq i}^{-1}\bigr]\longrightarrow A_{\leq j}\bigl[S_{\leq j}^{-1}\bigr].
\]
The first functor is a cobase change of $A_{\leq i}\to A_{\leq j}$, which is $i$-connective (\lk{section*.514}{Lemma\nobreakspace 5.3.25\null \nobreakspace\textup{{\textup  {(ii)}}\null }}).
The second is a cobase change of a coproduct of functors $S_k\times\walkingid$ with $k>i$ (\lk{section*.1174}{Lemma\nobreakspace 10.2.3\null \nobreakspace\textup{{\textup  {(ii)}}\null }}), which are $i$-connective by \lk{lemma.10.2.6}{Lemma\nobreakspace 10.2.6\null }.
Since $i$-connective functors are closed under pushouts, small colimits, and composition (\lk{section*.505}{Corollary\nobreakspace 5.3.21\null \nobreakspace\textup{{\textup  {(ii)}}\null }}), the composite is $i$-connective.
\end{proof}

\begin{definition}[Elements that invert a set of generators]
\label{def:unival-inverting-elements}
Let $F\in\Seg(\Mol_n^+)$, and put $C_\bullet:=\Flag(F)$ (\lk{notation.10.1.5}{Notation\nobreakspace 10.1.5\null }).
\begin{enumerate}[label=\textup{(\arabic*)}]
  \item\ilb{item:unival-inverting-elements-cells} For $1\leq k\leq n$, a \emph{$k$-cell} of $F$ is an element $x\in F((\walkingid^{n-k})^*c_k)$, that is, a map of flags $x\colon(c_k)_{\leq\bullet}\to C_\bullet$ (\lk{lemma.10.1.6}{Lemma\nobreakspace 10.1.6\null }).
  It is \emph{invertible} if the $k$-cell $x_k\colon c_k\to C_k$ is invertible in $C_k$ (\lk{definition.10.2.1}{Definition\nobreakspace 10.2.1\null }).
  \item\ilb{item:unival-inverting-elements-space} Let $A\in\Mol_n$, let $x\in F(A)$, and let $e\in\Gen_k(A)$.
  We write $x|_e$ for the $k$-cell $x\circ\gamma(e)_{\leq\bullet}$ of~$F$.
  For a set $S\subseteq\pi_0\Gen_{>0}(A)$, we write
  \[
    F(A)_{S\textup{-inv}}\subseteq F(A)
  \]
  for the union of the path components of elements $x$ such that $x|_e$ is invertible for every $\Gamma\in S$ and every $e\in\Gamma$.
\end{enumerate}
\end{definition}

The $k$-cells of $F$ between two given parallel $(k-1)$-cells form the same space as the corresponding $k$-cells of $C_k$.
Hence a $k$-cell $x$ of $F$ is invertible if and only if it has an inverse in $F$, that is, a $k$-cell $y$ such that $y\circ_{k-1}x$ and $x\circ_{k-1}y$ are equivalent to identities relative to their boundaries.
The generator $e$ determines a unique occurrence of $(\walkingid^{n-k})^*\gamma(e)$ in $A$ (\lk{theorem.7.2.35}{Theorem\nobreakspace 7.2.35\null }), and $x|_e$ is the restriction of $x$ along it.

\begin{proposition}[The flag of a localized molecule corepresents inverting elements]
\label{prop:unival-presentation-flag-universal}
Let $A\in\Mol_n$ and $S\subseteq\pi_0\Gen_{>0}(A)$, and let $F\in\Seg(\Mol_n^+)$.
Restriction along $A_{\leq\bullet}\to P_{A,S}$ and \lk{lemma.10.1.6}{Lemma\nobreakspace 10.1.6\null } induce an equivalence, natural in $F$,
\[
  \Map_{\fCatn{n}}\bigl(P_{A,S},\Flag(F)\bigr)\xrightarrow{\;\simeq\;}F(A)_{S\textup{-inv}}.
\]
\end{proposition}
\begin{proof}[prf:unival-presentation-flag-universal]
Put $C_\bullet:=\Flag(F)$.
For $1\leq k\leq n$ and $D\in\Catn{k}$, the diagram $D_{[k,n]}$ is left Kan extended from level $k$, so $\Map(D_{[k,n]},C_\bullet)\simeq\Map(D,C_k)$.
Since $\fCatn{n}$ is a full subcategory of $\Fun([n],\Catn{n})$ (\lk{definition.2.4.3}{Definition\nobreakspace 2.4.3\null }), mapping the pushout of \lk{notation.10.2.7}{Notation\nobreakspace 10.2.7\null } into $C_\bullet$ gives the pullback square
\[
  \dg{140}{240.9401pt}{28.31947pt}{28.31947pt}
\]
The lower map sends $x$ to the maps $e\mapsto(x|_e)_k$.
The right vertical map is a monomorphism onto the families of invertible cells (\lk{section*.60}{Proposition\nobreakspace 1.1.28\null \nobreakspace\textup{{\textup  {(i)}}\null }}, \lk{definition.10.2.1}{Definition\nobreakspace 10.2.1\null }).
Hence the left vertical map is a monomorphism whose image corresponds to $F(A)_{S\textup{-inv}}$ under \lk{lemma.10.1.6}{Lemma\nobreakspace 10.1.6\null } (\lk{definition.10.2.9}{Definition\nobreakspace 10.2.9\null }).
\end{proof}

\section{Localization presentations}\label{sec:unival-presentations}

\begin{definition}[Localization presentations]
\label{def:unival-localization-presentation}
Let $n\geq0$ and $X\in\Mol_n$.
\begin{enumerate}[label=\textup{(\arabic*)}]
  \item\ilb{item:unival-localization-presentation-datum} A \emph{localization presentation} of $X$ is a pair $(r,S)$ of a morphism $r\colon A\actto X$ in $\Mol_n$ (\lk{definition.3.1.1}{Definition\nobreakspace 3.1.1\null }) and a set $S\subseteq\pi_0\Gen_{>0}(A)$ of inverted generators such that $r$ sends every generator in $S$ to an invertible cell and induces an equivalence
  \[
    A[S^{-1}]\xrightarrow{\;\simeq\;}X
    \qquad\text{in }\Catn{n}
  \]
  (\lk{definition.10.2.2}{Definition\nobreakspace 10.2.2\null }, \lk{section*.1173}{Lemma\nobreakspace 10.2.3\null \nobreakspace\textup{{\textup  {(i)}}\null }}).
  Its \emph{augmentation} is the map of flags $u_{r,S}\colon P_{A,S}\to X_{\leq\bullet}$ adjoint to this equivalence (\lk{lemma.10.2.8}{Lemma\nobreakspace 10.2.8\null }, \lk{section*.163}{Lemma\nobreakspace 2.4.4\null \nobreakspace\textup{{\textup  {(ii)}}\null }}).
  \item\ilb{item:unival-localization-presentation-index} The \emph{index of localization presentations} $\Res_{\mathrm{loc}}(X)\hookrightarrow\Res_{\Luniv}(X)$ is the full subcategory spanned by the roofs $(P_{A,S},u_{r,S})$ of localization presentations of $X$ (\lk{section*.1169}{Definition\nobreakspace 10.1.3\null \nobreakspace\textup{{\textup  {(2)}}\null }}).
\end{enumerate}
\end{definition}

We write $(r,S)$ for the object $(P_{A,S},u_{r,S})$ of $\Res_{\mathrm{loc}}(X)$.
By the universal property of $P_{A,S}$, a morphism $(r,S)\to(r',S')$ is a map of flags $A_{\leq\bullet}\to P_{A',S'}$ over $X_{\leq\bullet}$ that sends every generator in $S$ to an invertible cell.
The pair $(\id_X,\varnothing)$ is a localization presentation with flag $X_{\leq\bullet}$, and it is the terminal object of $\Res_{\mathrm{loc}}(X)$.

\begin{lemma}[Smallness of the index]
\label{lem:unival-presentation-index-small}
For every $X\in\Mol_n$, the $\infty$-category $\Res_{\mathrm{loc}}(X)$ is essentially small.
\end{lemma}
\begin{proof}[prf:unival-presentation-index-small]
Since $\Mol_n$ is essentially small (\lk{corollary.3.1.17}{Corollary\nobreakspace 3.1.17\null }) and every molecule has a small set of components of generators, the localization presentations of $X$ have a small set of representatives.
The corresponding roofs span a full subcategory of the locally small $\infty$-category $\Res_{\Luniv}(X)$ (\lk{section*.1169}{Definition\nobreakspace 10.1.3\null \nobreakspace\textup{{\textup  {(2)}}\null }}), which is therefore essentially small.
\end{proof}

\begin{example}[A non-inverted edge carrying a noninvertible arrow]
\label{ex:unival-unmarked-edge}
Regard the point $X=c_0$ as a $2$-molecule by its unique mark $c_2\to c_0$.
Consider the roof $R\in\Res_{\Luniv}(X)$ with $R_0=\{x,y\}$, with $R_1$ the free $1$-category on $f\colon x\to y$ and $g\colon y\to x$, and with $R_2=c_0$.

If a localization presentation $(r\colon A\actto X,S)$ inverts every generating arrow of $A$, then all objects of $A$ are equivalent in $(P_{A,S})_1$.
Since only identities are invertible in $R_1$, every map $P_{A,S}\to R$ over $X$ is then constant on objects.

Now let $A$ be the $2$-molecule of \lk{figure.10.1}{Figure\nobreakspace 10.1\null }.
It has four objects, generating arrows $a,b,c,e^-,e^+$, and two generating $2$-cells $\eta\colon e^-\Rightarrow b\circ_0a$ and $\varepsilon\colon c\circ_0b\Rightarrow e^+$.
Put $S=\{e^-,e^+,\eta,\varepsilon\}$.
In $A[S^{-1}]$, the arrow $b$ has the left inverse $(e^+)^{-1}c$ and the right inverse $a(e^-)^{-1}$.
Thus $b$ is invertible, and so are $a$ and $c$.
Hence $A[S^{-1}]\simeq c_0$ (\lk{lemma.10.2.5}{Lemma\nobreakspace 10.2.5\null }), and $S$ defines a localization presentation of~$X$.
The assignment $a,c\mapsto f$, $b\mapsto g$, $e^-\mapsto\id_x$, $e^+\mapsto\id_y$ defines a map $P_{A,S}\to R$ over $X$ that is surjective on objects.
\begin{figure}[htbp]
\centering
\dg{141}{117.20726pt}{39.02174pt}{39.02174pt}
\qquad
\parbox{4.4cm}{%
\begin{equations*}[rL]
  \eta&\colon e^-\Longrightarrow b\circ_0 a,\\
  \varepsilon&\colon c\circ_0 b\Longrightarrow e^+.
\end{equations*}}
\caption{String diagram of the $2$-molecule $A$, whose four objects are labelled by their images in $R_0=\{x,y\}$. The inverted arrows $e^\pm$ are blue, and the two $2$-cells $\eta,\varepsilon$ are inverted.}
\label{fig:unival-unmarked-edge}
\end{figure}
\end{example}

The example shows why a localization presentation may leave some generators uninverted.
The blisters of \lk{construction.10.4.4}{Construction\nobreakspace 10.4.4\null } extend it to all dimensions and to arbitrarily many parallel copies of $a$ and $b$.
They are one of the two local models from which the proof of \lk{theorem.10.7.3}{Theorem\nobreakspace 10.7.3\null } builds new localization presentations.

\section{Local models}\label{sec:unival-local-models}

The proof of the Localization Formula modifies a localization presentation near one generator at a time.
This section constructs the molecules that it inserts.
They are iterated double-cones over a subdivided arrow and over a planar diagram, the planar blister (\lk{construction.10.4.4}{Construction\nobreakspace 10.4.4\null }, \lk{construction.10.4.13}{Construction\nobreakspace 10.4.13\null }).
Inverting the chosen generators collapses each of them to a point (\lk{lemma.10.4.14}{Lemma\nobreakspace 10.4.14\null }).
We also show that relative suspension carries these models, with their boundaries, to the dimension in which they are inserted (\lk{lemma.10.4.8}{Lemma\nobreakspace 10.4.8\null }).

\begin{notation}[Categorical boundary]
\label{not:unival-categorical-boundary}
For $n\geq1$ and an $n$-molecule $P=(c_n\actto P)\in\Mol_n$, we write $\partial_{\mathrm{cat}}(P):=\Supp(\partial c_n\to P)\in\Free_n$ for the categorical support of its boundary (\lk{definition.3.1.1}{Definition\nobreakspace 3.1.1\null }, \lk{lemma.3.1.12}{Lemma\nobreakspace 3.1.12\null }).
\end{notation}

\begin{lemma}[Boundary profile of a double-cone]
\label{lem:unival-double-cone-profile}
Let $m\geq1$, let $C,Q\in\Mol_m$, and let $\beta\colon\partial Q\xrightarrow{\simeq}\partial C$ be an equivalence in $\partial\Mol_m$ (\lk{definition.3.1.1}{Definition\nobreakspace 3.1.1\null }, \lk{definition.3.1.10}{Definition\nobreakspace 3.1.10\null }).
Then the $(m+1)$-molecule $\At(Q,C)\circ_m\At(C,Q)$ formed using $\beta$ (\lk{definition.3.3.1}{Definition\nobreakspace 3.3.1\null }, \lk{section*.276}{Theorem\nobreakspace 3.2.3\null \nobreakspace\textup{{\textup  {(ii)}}\null }}, \lk{section*.277}{Theorem\nobreakspace 3.2.3\null \nobreakspace\textup{{\textup  {(iii)}}\null }}) and the identity extension $\walkingid^*C$ (\lk{section*.278}{Theorem\nobreakspace 3.2.3\null \nobreakspace\textup{{\textup  {(iv)}}\null }}) both have the boundary profile given by two copies of $C$ glued along $\partial C$.
\end{lemma}
\begin{proof}[prf:unival-double-cone-profile]
By \lk{section*.310}{Lemma\nobreakspace 3.4.1\null \nobreakspace\textup{{\textup  {(ii)}}\null }} and \lk{section*.311}{Lemma\nobreakspace 3.4.1\null \nobreakspace\textup{{\textup  {(iii)}}\null }}, the composite $\At(Q,C)\circ_m\At(C,Q)$ has source $m$-face $\partial_m^-\At(C,Q)\simeq C$ and target $m$-face $\partial_m^+\At(Q,C)\simeq C$, glued along $\partial C$.
By \lk{section*.276}{Theorem\nobreakspace 3.2.3\null \nobreakspace\textup{{\textup  {(ii)}}\null }} and \lk{section*.278}{Theorem\nobreakspace 3.2.3\null \nobreakspace\textup{{\textup  {(iv)}}\null }}, $\partial(\walkingid^*C)$ is likewise two copies of $C$ glued along $\partial C$.
\end{proof}

\needspace{8\baselineskip}
\begin{construction}[Iterated double-cones]
\label{con:unival-iterated-double-cone}
Let $m$, $C$, $Q$, and $\beta$ be as in \lk{lemma.10.4.2}{Lemma\nobreakspace 10.4.2\null }.
Set $\mathrm{DC}_m(Q,C):=\At(Q,C)\circ_m\At(C,Q)\in\Mol_{m+1}$.
Inductively for $s\geq0$, define
\[
  D^{(s)}:=\mathrm{DC}_m^{(s)}(Q,C)\in\Mol_{m+s},
  \qquad
  C^{(s)}:=(\walkingid^s)^*C\in\Mol_{m+s},
\]
together with a boundary equivalence $\beta^{(s)}\colon\partial D^{(s)}\xrightarrow{\simeq}\partial C^{(s)}$ by setting $D^{(0)}:=Q$, $\beta^{(0)}:=\beta$, and
\[
  D^{(s+1)}:=\mathrm{DC}_{m+s}\bigl(D^{(s)},C^{(s)}\bigr),
\]
formed using $\beta^{(s)}$.
By \lk{lemma.10.4.2}{Lemma\nobreakspace 10.4.2\null }, $\partial D^{(s+1)}$ and $\partial C^{(s+1)}$ both consist of two copies of $C^{(s)}$ glued along $\partial C^{(s)}$, and $\beta^{(s+1)}$ is the boundary equivalence that is the identity on the source copy and on the target copy of~$C^{(s)}$.

For $s\geq0$, let $i^{(s)}\colon Q\to D^{(s)}$ be the composite of the shared-boundary inclusions $D^{(0)}\to D^{(1)}\to\cdots\to D^{(s)}$.
For $0\leq k<m$, the \emph{exterior $k$-generator space}
\[
  \Gen_k^{\mathrm{ext}}\bigl(D^{(s)}\bigr)\subseteq\Gen_k\bigl(D^{(s)}\bigr)
\]
is the union of the path components that meet the image of the map $\Gen_k(\partial_{\mathrm{cat}}(C^{(s)}))\to\Gen_k(D^{(s)})$ induced by $(\beta^{(s)})^{-1}$.
For a set $S_0\subseteq\pi_0\Gen_{>0}(Q)$ of inverted generators, the \emph{iterated set of inverted generators} is
\[
  S^{(s)}:=i^{(s)}_*(S_0)\cup\bigcup_{j=m+1}^{m+s}\pi_0\Gen_j\bigl(D^{(s)}\bigr)\subseteq\pi_0\Gen_{>0}\bigl(D^{(s)}\bigr).
\]
\end{construction}

\begin{construction}[Blisters]
\label{con:unival-blister}
Let $L\geq0$.
The \emph{planar blister} $\mathrm{Bl}_L^{(2)}\in\Mol_2$ (\lk{figure.10.2}{Figure\nobreakspace 10.2\null }) is the free $2$-category on the objects $0,1,2,3$, the arrows
\[
  \ell,h\colon0\to3,\quad e^-\colon0\to2,\quad z\colon2\to3,\quad e^+\colon1\to3,\quad a_i\colon0\to1,\quad b_i\colon1\to2\quad(0\leq i\leq L),
\]
and the $2L+4$ $2$-cells
\begin{equations*}[rL1rL1rL]
  \theta^-&\colon\ell\Rightarrow ze^-, & \eta&\colon e^-\Rightarrow b_0a_0, & \varepsilon&\colon zb_L\Rightarrow e^+,\\
  \theta^+&\colon e^+a_L\Rightarrow h, & \mu_i&\colon a_{i-1}\Rightarrow a_i, & \nu_i&\colon b_{i-1}\Rightarrow b_i\quad(1\leq i\leq L).
\end{equations*}
Its mark is the $\circ_1$-composite (\lk{section*.277}{Theorem\nobreakspace 3.2.3\null \nobreakspace\textup{{\textup  {(iii)}}\null }}) of the whiskered $2$-atoms (\lk{definition.3.3.1}{Definition\nobreakspace 3.3.1\null }) of the chain
\[
  \ell\xRightarrow{\;\theta^-\;}ze^-\xRightarrow{\;z\eta\;}zb_0a_0\Longrightarrow\cdots\Longrightarrow zb_La_L\xRightarrow{\;\varepsilon a_L\;}e^+a_L\xRightarrow{\;\theta^+\;}h,
\]
whose middle part consists, for $1\leq i\leq L$ in increasing order, of the pairs
\[
  zb_{i-1}a_{i-1}\xRightarrow{\;zb_{i-1}\mu_i\;}zb_{i-1}a_i\xRightarrow{\;z\nu_ia_i\;}zb_ia_i .
\]
Its source and target $1$-faces are $\ell$ and $h$ (\lk{section*.311}{Lemma\nobreakspace 3.4.1\null \nobreakspace\textup{{\textup  {(iii)}}\null }}), and its boundary profile is identified with $\partial(\walkingid^*c_1)$ by sending the two copies of $c_1$ to $\ell$ and $h$ (\lk{section*.276}{Theorem\nobreakspace 3.2.3\null \nobreakspace\textup{{\textup  {(ii)}}\null }}).
For every $d\geq2$, define using \lk{construction.10.4.3}{Construction\nobreakspace 10.4.3\null }
\[
  \mathrm{Bl}_L^{(d)}:=\mathrm{DC}_2^{(d-2)}\bigl(\mathrm{Bl}_L^{(2)},\,\walkingid^*c_1\bigr)\in\Mol_d,
  \qquad
  S_{\mathrm{Bl}}^{(d)}:=\{e^-,e^+\}\cup\bigcup_{j=2}^d\pi_0\Gen_j\bigl(\mathrm{Bl}_L^{(d)}\bigr).
\]
\end{construction}

\begin{figure}[htbp]
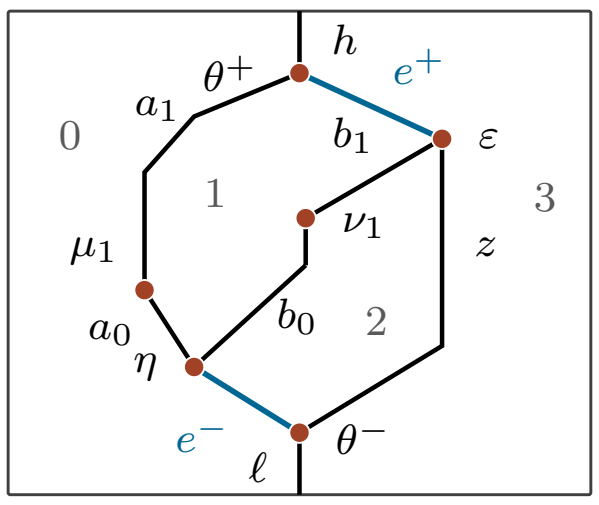

\centering
\dg{142}{110.2081pt}{46.67407pt}{46.67409pt}
\caption{String diagram of the planar blister $\mathrm{Bl}_1^{(2)}\in\Mol_2$. The inverted arrows $e^\pm$ are blue, and the six $2$-cells $\theta^-,\eta,\mu_1,\nu_1,\varepsilon,\theta^+$ are inverted.}
\label{fig:unival-blister}
\end{figure}

The blister contains the diagram of \lk{figure.10.1}{Figure\nobreakspace 10.1\null }, with $z$ in the place of~$c$.
It has $L+1$ parallel copies of $a$ and of $b$, and its iterates $\mathrm{Bl}_L^{(d)}$ extend it to every dimension $d\geq2$.

We next describe the generators and the localizations of iterated double-cones.

\begin{lemma}[Iterated suspension of a product with a space]
\label{lem:unival-iterated-suspension-product}
For every $m\geq0$, every $r\geq0$, every space $K\in\Spa$, and every $A\in\Catn{r}$, there is an equivalence in $\Catn{m+r}$, natural in $K$ and $A$,
\[
  \Sigma^m(K\times A)\;\simeq\;(K\times\Sigma^m A)\mathop{\amalg}_{K\times\partial c_m}\partial c_m,
\]
where $K\times\partial c_m\to K\times\Sigma^m A$ is $K\times\Sigma^m(\varnothing\to A)$.
\end{lemma}
\begin{proof}[prf:unival-iterated-suspension-product]
We induct on $m\geq0$.
For $m=0$, both sides equal $K\times A$.
For $m=1$, this is the product formula of \lk{lemma.4.1.7}{Lemma\nobreakspace 4.1.7\null }.
For $m\geq2$, assume the formula holds for $m-1$, and apply $\Sigma$ to it.
The functor $\Sigma$ followed by the forgetful functor preserves pushouts (\lk{lemma.4.1.7}{Lemma\nobreakspace 4.1.7\null }), and $\Sigma\partial c_{m-1}\simeq\partial c_m$ (\lk{lemma.4.1.5}{Lemma\nobreakspace 4.1.5\null }).
The $m=1$ formula rewrites $\Sigma(K\times\Sigma^{m-1}A)$ and $\Sigma(K\times\partial c_{m-1})$, and both acquire the same summand $\partial c_1$ along $K\times\partial c_1$.
Pushout pasting cancels this summand and gives the formula for~$m$.
\end{proof}

\needspace{8\baselineskip}
\begin{lemma}[Pushout-suspension transport of attachments and collapses]
\label{lem:unival-suspension-transport}
Let $t\geq0$, let $p\in\{0,1\}$, and let $r\geq p$.
Let $b\colon\partial c_{t+p}\to B$ be a functor in $\Catn{t+r}$ (with $\partial c_0:=\varnothing$).
Define $F\colon(\Catn{r})_{\partial c_p/}\to(\Catn{t+r})_{B/}$ by
\[
  F(Y):=B\mathop{\amalg}_{\partial c_{t+p}}\Sigma^t Y,
\]
formed along $b$ and along $\Sigma^t(\partial c_p\to Y)$, where $\Sigma^t\partial c_p\simeq\partial c_{t+p}$ (\lk{lemma.4.1.5}{Lemma\nobreakspace 4.1.5\null }).
The second legs $\iota_Y\colon\Sigma^t Y\to F(Y)$ of these pushouts are natural in~$Y$.
Let $X\in(\Catn{r})_{\partial c_p/}$.
\begin{enumerate}[label=\textup{(\roman*)}]
  \item\ilb{item:unival-suspension-transport-attachments} For every $0\leq j\leq r$, every $K\in\Spa$, and every $\pi\colon K\to\Map(\partial c_j,X)$, let $F_*\pi\colon K\to\Map(\partial c_{t+j},F(X))$ be the composite of $\pi$ with $\iota_X\circ\Sigma^t\colon\Map(\partial c_j,X)\to\Map(\partial c_{t+j},F(X))$.
  For each $e\in K$, write $\chi_e\colon c_j\to X[\pi]$ and $\chi^F_e\colon c_{t+j}\to F(X)[F_*\pi]$ for the attached-cell inclusions.
  Then the canonical functor under $F(X)$ induced by $F(X\to X[\pi])$ and by $\iota_{X[\pi]}\circ\Sigma^t$ on the attached $j$-cells,
  \[
    \theta_\pi\colon F(X)[F_*\pi]\xrightarrow{\;\simeq\;}F\bigl(X[\pi]\bigr),
  \]
  is an equivalence, natural in $\pi$, and $\theta_\pi\circ\chi^F_e\simeq\iota_{X[\pi]}\circ\Sigma^t\chi_e$ for every $e\in K$.
  \item\ilb{item:unival-suspension-transport-collapses} Let $1\leq j\leq r$, let $K\in\Spa$, let $s\colon K\times c_j\to X$, and let $u\colon X\to Z$ and $v\colon K\times c_{j-1}\to Z$ be the legs of the pushout $Z:=X\amalg_{K\times c_j}(K\times c_{j-1})$ formed along $K\times\walkingid$.
  Let $F_*s\colon K\times c_{t+j}\to F(X)$ and $F_*v\colon K\times c_{t+j-1}\to F(Z)$ be the functors that restrict to $\iota_X\circ\Sigma^t(s_e)$ and $\iota_Z\circ\Sigma^t(v_e)$ over each $e\in K$.
  Then $F(u)$ and $F_*v$ induce an equivalence
  \[
    F(X)\mathop{\amalg}_{K\times c_{t+j}}(K\times c_{t+j-1})
    \xrightarrow{\;\simeq\;}
    F(Z),
  \]
  where the pushout is formed along $F_*s$ and $K\times\walkingid$.
  \item\ilb{item:unival-suspension-transport-free} Suppose that $B$ and $X$ are free, and for $p=1$ suppose that $\partial c_1\to X$ sends the two objects of $\partial c_1$ to distinct contractible path components of $\Gen_0(X)$.
  Then $F(X)$ is free, and for every $i\geq0$, the functors $B\to F(X)$ and $\iota_X\circ\Sigma^t$ induce an equivalence
  \[
    \Gen_i(B)\amalg\bigl(\Gen_{i-t}(X)\setminus\Gen_{i-t}(\partial c_p)\bigr)
    \xrightarrow{\;\simeq\;}
    \Gen_i\bigl(F(X)\bigr),
  \]
  with $\Gen_{i-t}(-):=\varnothing$ for $i<t$.
\end{enumerate}
\end{lemma}
\begin{proof}[prf:unival-suspension-transport]
We use \lk{lemma.10.4.5}{Lemma\nobreakspace 10.4.5\null } at $m=t$.

\emph{Assertion~\lk{section*.1188}{\textup{{\textup  {(i)}}\null }}.}
Because $\Sigma^t$ followed by the forgetful functor preserves pushouts (\lk{lemma.4.1.7}{Lemma\nobreakspace 4.1.7\null }), we have
\[
  \Sigma^t\bigl(X[\pi]\bigr)
  \;\simeq\;
  \Sigma^t X\mathop{\amalg}_{\Sigma^t(K\times\partial c_j)}\Sigma^t(K\times c_j)
\]
(\lk{definition.2.1.1}{Definition\nobreakspace 2.1.1\null }).
By \lk{lemma.10.4.5}{Lemma\nobreakspace 10.4.5\null }, $\Sigma^t\partial c_j\simeq\partial c_{t+j}$, and $\Sigma^t c_j\simeq c_{t+j}$ (\lk{lemma.4.1.5}{Lemma\nobreakspace 4.1.5\null }), the map $\Sigma^t(K\times\partial c_j)\to\Sigma^t(K\times c_j)$ is the cobase change of $K\times\partial c_{t+j}\to K\times c_{t+j}$ along
\[
  K\times\partial c_{t+j}\longrightarrow(K\times\partial c_{t+j})\mathop{\amalg}_{K\times\partial c_t}\partial c_t.
\]
Pushout pasting gives $\Sigma^t X\amalg_{K\times\partial c_{t+j}}(K\times c_{t+j})\xrightarrow{\simeq}\Sigma^t(X[\pi])$ along the adjoint of $\Sigma^t\circ\pi$.
Cobase change along $b$ commutes with this pushout and shows that $\theta_\pi$ is an equivalence satisfying $\theta_\pi\circ\chi^F_e\simeq\iota_{X[\pi]}\circ\Sigma^t\chi_e$ for every $e\in K$.

\emph{Assertion~\lk{section*.1189}{\textup{{\textup  {(ii)}}\null }}.}
By naturality of \lk{lemma.10.4.5}{Lemma\nobreakspace 10.4.5\null } and $\Sigma^t\walkingid\simeq\walkingid$ (\lk{lemma.4.1.5}{Lemma\nobreakspace 4.1.5\null }), the map $\Sigma^t(K\times\walkingid)$ is the cobase change of $K\times\walkingid\colon K\times c_{t+j}\to K\times c_{t+j-1}$ along $K\times c_{t+j}\to(K\times c_{t+j})\amalg_{K\times\partial c_t}\partial c_t$.
Pushout pasting on the span $X\leftarrow K\times c_j\to K\times c_{j-1}$ and cobase change along $b$ give the asserted equivalence.

\emph{Assertion~\lk{section*.1190}{\textup{{\textup  {(iii)}}\null }}.}
By the hypothesis on $\partial c_p\to X$, the category $X$ is obtained from $\partial c_p$ by attaching the generators of $\Gen_j(X)\setminus\Gen_j(\partial c_p)$ in increasing order of $j\in\{0,\dots,r\}$ (\lk{definition.2.1.2}{Definition\nobreakspace 2.1.2\null }, \lk{lemma.2.1.7}{Lemma\nobreakspace 2.1.7\null }).
We have $F(\partial c_p)=B\amalg_{\partial c_{t+p}}\partial c_{t+p}\simeq B$.
By \lk{section*.1188}{\textup{{\textup  {(i)}}\null }}, $F(X)$ is obtained from $B$ by attaching these generators as $(t+j)$-cells in increasing order of dimension.
Each attachment to a free category produces a free category whose generators are the previous generators together with the attached family (\lk{lemma.2.8.2}{Lemma\nobreakspace 2.8.2\null }), and the assertion follows by induction on~$j$.
\end{proof}

\begin{lemma}[Boundaries of identity-extended atoms are suspended spheres]
\label{lem:unival-identity-atom-boundary}
Let $k\geq0$, let $C_\Gamma=\At(B_\Gamma)\in\Mol_k$ be a $k$-atom with profile $b_\Gamma\colon\partial c_k\to B_\Gamma$ (with $B_\Gamma:=\varnothing$ and $\partial_{\mathrm{cat}}(c_0):=\varnothing$ if $k=0$), and put $F_0:=B_\Gamma\amalg_{\partial c_k}\Sigma^k(-)$ (\lk{lemma.10.4.6}{Lemma\nobreakspace 10.4.6\null }).
Then for every $r\geq0$:
\begin{enumerate}[label=\textup{(\roman*)}]
  \item\ilb{item:unival-identity-atom-boundary-transport} regarding $\mathbb S^{r-1}\in\Spa=\Catn{0}$, there is an equivalence under $B_\Gamma$,
  \[
    \partial_{\mathrm{cat}}\bigl((\walkingid^r)^*C_\Gamma\bigr)
    \;\simeq\;
    F_0\bigl(\mathbb S^{r-1}\bigr)
    \;=\;
    B_\Gamma\mathop{\amalg}_{\partial c_k}\Sigma^k\bigl(\mathbb S^{r-1}\bigr),
  \]
  that identifies the boundary functor $\partial_{\mathrm{cat}}((\walkingid^r)^*C_\Gamma)\to C_\Gamma\simeq F_0(c_0)$ with $F_0(\mathbb S^{r-1}\to c_0)$;
  \item\ilb{item:unival-identity-atom-boundary-generators} $\partial_{\mathrm{cat}}((\walkingid^r)^*C_\Gamma)\in\Catn{k}$ is free, with $\Gen_j(\partial_{\mathrm{cat}}((\walkingid^r)^*C_\Gamma))\simeq\Gen_j(B_\Gamma)$ for $0\leq j<k$, $\Gen_k(\partial_{\mathrm{cat}}((\walkingid^r)^*C_\Gamma))\simeq\mathbb S^{r-1}$, and $\Gen_j(\partial_{\mathrm{cat}}((\walkingid^r)^*C_\Gamma))=\varnothing$ for $j>k$.
\end{enumerate}
\end{lemma}
\begin{proof}[prf:unival-identity-atom-boundary]
\emph{Assertion~\lk{section*.1192}{\textup{{\textup  {(i)}}\null }}.}
We induct on $r\geq0$.
For $r=0$ and $k\geq1$, the category $\partial_{\mathrm{cat}}(C_\Gamma)$ is $B_\Gamma$, with the attachment leg as boundary functor (\lk{section*.310}{Lemma\nobreakspace 3.4.1\null \nobreakspace\textup{{\textup  {(ii)}}\null }}), and for $k=0$ both are empty by convention.
On the other side, $F_0(\varnothing)=B_\Gamma\amalg_{\partial c_k}\partial c_k\simeq B_\Gamma$, because $\Sigma^k\varnothing\simeq\partial c_k$ (\lk{lemma.4.1.5}{Lemma\nobreakspace 4.1.5\null }).
Every identity extension of $C_\Gamma$ has underlying category $B_\Gamma\amalg_{\partial c_k}c_k\simeq F_0(c_0)$.
For the step from $r$ to $r+1$, \lk{section*.263}{Lemma\nobreakspace 3.1.12\null \nobreakspace\textup{{\textup  {(iii)}}\null }} and \lk{section*.278}{Theorem\nobreakspace 3.2.3\null \nobreakspace\textup{{\textup  {(iv)}}\null }} give
\[
  \partial_{\mathrm{cat}}\bigl((\walkingid^{r+1})^*C_\Gamma\bigr)
  \;\simeq\;
  C_\Gamma\mathop{\amalg}_{\partial_{\mathrm{cat}}((\walkingid^r)^*C_\Gamma)}C_\Gamma,
\]
whose boundary functor to $C_\Gamma$ is the fold map $(\id,\id)$.
By the induction hypothesis and pushout preservation of $F_0$ (\lk{lemma.4.1.7}{Lemma\nobreakspace 4.1.7\null }), this yields $F_0(c_0\amalg_{\mathbb S^{r-1}}c_0)\simeq F_0(\mathbb S^r)$ with fold map $F_0(\mathbb S^r\to c_0)$.

\emph{Assertion~\lk{section*.1193}{\textup{{\textup  {(ii)}}\null }}.}
Since $\mathbb S^{r-1}$ is a free $0$-category with $\Gen_0(\mathbb S^{r-1})=\mathbb S^{r-1}$, \lk{section*.1190}{Lemma\nobreakspace 10.4.6\null \nobreakspace\textup{{\textup  {(iii)}}\null }} with $p=0$ gives the asserted generator spaces.
\end{proof}

\needspace{8\baselineskip}
\begin{lemma}[Relative suspension of molecules]
\label{lem:unival-relative-suspension}
Let $k\geq0$, let $b\colon\partial c_k\actto B$ be a $k$-profile (\lk{definition.3.1.1}{Definition\nobreakspace 3.1.1\null }), let $p\in\{0,1\}$ with $p\leq k$, and put $t:=k-p$.
Let $r\geq p$ and $D\in\{c_r,\partial c_r\}$, with $r\geq2$ if $p=1$ and $D=\partial c_r$.
For $(M,m)\in\Mol(D)$, write $x_M\colon\partial c_p\to D\xrightarrow{m}M$ for the functor given by the $0$-dimensional faces of $D$ if $p=1$, and for the unique functor out of $\partial c_0=\varnothing$ if $p=0$.
We say that $(M,m)$ has \emph{separated poles} if $p=0$, or if $p=1$ and the two objects given by $x_M$ lie in distinct contractible path components of $\Gen_0(M)$.
Write $\Mol^{\natural}(D)\subseteq\Mol(D)$ for the full subcategory of molecules with separated poles, and $\Mol_r^{\natural}:=\Mol^{\natural}(c_r)$.
For $(M,m)\in\Mol^{\natural}(D)$, define
\[
  F_b(M):=B\mathop{\amalg}_{\partial c_k}\Sigma^tM\in\Catn{t+r},
  \qquad
  F_b(m):=\iota_M\circ\Sigma^tm\colon\Sigma^tD\longrightarrow F_b(M),
\]
where the pushout is formed along $b$ and $\Sigma^tx_M$, using $\Sigma^t\partial c_p\simeq\partial c_k$, $\Sigma^tc_r\simeq c_{t+r}$, and $\Sigma^t\partial c_r\simeq\partial c_{t+r}$ (\lk{lemma.4.1.5}{Lemma\nobreakspace 4.1.5\null }), and $\iota_M\colon\Sigma^tM\to F_b(M)$ is the pushout leg.
Thus $F_b$ is the functor $F$ of \lk{lemma.10.4.6}{Lemma\nobreakspace 10.4.6\null } for~$b$.
\begin{enumerate}[label=\textup{(\roman*)}]
  \item\ilb{item:unival-relative-suspension-molecule} For every $(M,m)\in\Mol^{\natural}(D)$, $(F_b(M),F_b(m))$ lies in $\Mol(\Sigma^tD)$, and this defines a functor $F_b\colon\Mol^{\natural}(D)\to\Mol(\Sigma^tD)$.
  For every $i\geq0$, the functors $B\to F_b(M)$ and $\iota_M\circ\Sigma^t$ induce an equivalence
  \[
    \Gen_i(B)\amalg\bigl(\Gen_{i-t}(M)\setminus\Gen_{i-t}(\partial c_p)\bigr)\xrightarrow{\;\simeq\;}\Gen_i\bigl(F_b(M)\bigr),
  \]
  with $\Gen_{i-t}(-):=\varnothing$ for $i<t$.
  \item\ilb{item:unival-relative-suspension-boundary} Let $(M,m)\in\Mol_r^{\natural}$ with $r\geq p+1$, and suppose that the support inclusion $j_M\colon\partial M\inertto M$ (\lk{definition.3.1.10}{Definition\nobreakspace 3.1.10\null }) is a monomorphism on every generator space.
  Then $\partial M\in\Mol^{\natural}(\partial c_r)$, the functor $F_b(j_M)\colon F_b(\partial M)\to F_b(M)$ is inert, and it exhibits an equivalence $F_b(\partial M)\xrightarrow{\simeq}\partial F_b(M)$ in $\partial\Mol_{t+r}$.
  \item\ilb{item:unival-relative-suspension-identity} For every $(M,m)\in\Mol_r^{\natural}$ and every $s\geq0$, $(\walkingid^s)^*M\in\Mol_{r+s}^{\natural}$ and $F_b((\walkingid^s)^*M)\simeq(\walkingid^s)^*F_b(M)$ in $\Mol_{t+r+s}$.
  Moreover, $(c_p,\id)\in\Mol_p^{\natural}$ and $F_b(c_p,\id)\simeq\At(B)$ in $\Mol_k$.
\end{enumerate}
\end{lemma}
\begin{proof}[prf:unival-relative-suspension]
\emph{Step~0: $b$ is active in $\Catn{t+r}$.}
The inclusion $\Catn{k}\hookrightarrow\Catn{t+r}$ is left adjoint to truncation $(-)_{\leq k}$ (\lk{section*.54}{Proposition\nobreakspace 1.1.24\null \nobreakspace\textup{{\textup  {(i)}}\null }}), which preserves inert functors (\lk{section*.93}{Lemma\nobreakspace 1.2.17\null \nobreakspace\textup{{\textup  {(i)}}\null }}).
In both categories the active functors are the left orthogonal of the inert functors (\lk{proposition.1.2.15}{Proposition\nobreakspace 1.2.15\null }, \lk{proposition.1.2.4}{Proposition\nobreakspace 1.2.4\null }).
For every inert functor $g$ of $\Catn{t+r}$, the functor $g_{\leq k}$ is inert, so $b\perp g_{\leq k}$ and hence $b\perp g$ in $\Catn{t+r}$ (\lk{proposition.1.2.3}{Proposition\nobreakspace 1.2.3\null }).

\emph{Assertion~\lk{section*.1195}{\textup{{\textup  {(i)}}\null }}.}
Because $M$ has separated poles, \lk{section*.1190}{Lemma\nobreakspace 10.4.6\null \nobreakspace\textup{{\textup  {(iii)}}\null }} applies to $F_b$ and $X=M$, and shows that $F_b(M)$ is free with the stated generators.
The functor $\Sigma^tm$ is active (\lk{proposition.4.1.8}{Proposition\nobreakspace 4.1.8\null }), and $\iota_M$ is active as a cobase change of the active functor $b$ (\lk{section*.83}{Proposition\nobreakspace 1.2.15\null \nobreakspace\textup{{\textup  {(i)}}\null }}).
Hence $F_b(m)=\iota_M\circ\Sigma^tm$ is active (\lk{section*.84}{Proposition\nobreakspace 1.2.15\null \nobreakspace\textup{{\textup  {(ii)}}\null }}).
A morphism $f\colon M\to M'$ of $\Mol^{\natural}(D)$ is a functor under $D$, hence under $\partial c_p$, and $F_b(f)\circ F_b(m)=\iota_{M'}\circ\Sigma^t(f\circ m)=F_b(m')$ by naturality of $\iota$.

\emph{Assertion~\lk{section*.1196}{\textup{{\textup  {(ii)}}\null }}.}
Since $r\geq p+1$, the functor $x_M$ factors through $\partial c_r\to c_r$, hence through $j_M$, and the factorization is $x_{\partial M}$.
For $p=0$, the profile $\partial M$ has separated poles by definition.
For $p=1$, the map $\Gen_0(j_M)$ is a monomorphism, so it maps each component of $\Gen_0(\partial M)$ that contains a pole equivalently onto the corresponding component of $\Gen_0(M)$ (\lk{lemma.1.1.5}{Lemma\nobreakspace 1.1.5\null }).
Hence these two components are contractible and distinct, and $\partial M\in\Mol^{\natural}(\partial c_r)$.

The functor $j_M$ is inert between free categories, so it is $\Free$ of a computad map and acts on generators by $e\mapsto j_M\circ e$ (\lk{theorem.2.6.2}{Theorem\nobreakspace 2.6.2\null }).
Its suspension $\Sigma^tj_M$ is again inert between free categories (\lk{proposition.4.1.8}{Proposition\nobreakspace 4.1.8\null }) and acts on generators by $e\mapsto\Sigma^tj_M\circ e$.
Since $\Sigma^tj_M\circ\Sigma^te=\Sigma^t(j_M\circ e)$, \lk{section*.1190}{Lemma\nobreakspace 10.4.6\null \nobreakspace\textup{{\textup  {(iii)}}\null }} for $b=\id_{\partial c_k}$ identifies $\Gen_i(\Sigma^tj_M)$ with the identity of $\Gen_i(\partial c_k)$ together with the restriction of $\Gen_{i-t}(j_M)$ to the complements of $\Gen_{i-t}(\partial c_p)$.
Hence $\Sigma^tj_M$ is $\Free$ of a computad map that is a monomorphism on every generator space.
Pushout pasting identifies the square
\[
  \dg{143}{105.12027pt}{28.1522pt}{28.1324pt}
\]
as a pushout, so $F_b(j_M)$ is inert by \lk{proposition.2.8.4}{Proposition\nobreakspace 2.8.4\null }.
Restricting the mark $F_b(m)$ along $\partial c_{t+r}\simeq\Sigma^t\partial c_r\to\Sigma^tc_r$ and using naturality of $\iota$ gives
\[
  F_b(m)|_{\partial c_{t+r}}\;\simeq\;F_b(j_M)\circ\iota_{\partial M}\circ\Sigma^t(\partial m)=F_b(j_M)\circ F_b(\partial m),
\]
a functor that is active by~\lk{section*.1195}{\textup{{\textup  {(i)}}\null }}, followed by an inert one.
By \lk{section*.88}{Proposition\nobreakspace 1.2.15\null \nobreakspace\textup{{\textup  {(vi)}}\null }}, this is the support factorization of $F_b(m)|_{\partial c_{t+r}}$, which defines $\partial F_b(M)$ (\lk{definition.3.1.10}{Definition\nobreakspace 3.1.10\null }).

\emph{Assertion~\lk{section*.1197}{\textup{{\textup  {(iii)}}\null }}.}
The identity extension precomposes the mark with $\walkingid^s\colon c_{r+s}\actto c_r$ (\lk{section*.278}{Theorem\nobreakspace 3.2.3\null \nobreakspace\textup{{\textup  {(iv)}}\null }}).
For $p=1$ we have $r\geq1$ and $\walkingid^s\circ\sigma_0^\epsilon=\sigma_0^\epsilon$ for both signs $\epsilon$ (\lk{section*.64}{Proposition\nobreakspace 1.1.28\null \nobreakspace\textup{{\textup  {(iii)}}\null }\nobreakspace\textup{{\textup  {(b)}}\null }}), so $x_M$ is unchanged and $(\walkingid^s)^*M$ has separated poles.
For $p=0$ there is no condition.
Since $\Sigma^t\walkingid\simeq\walkingid$ (\lk{lemma.4.1.5}{Lemma\nobreakspace 4.1.5\null }), $F_b(m\circ\walkingid^s)=\iota_M\circ\Sigma^tm\circ\walkingid^s=F_b(m)\circ\walkingid^s$.
For $p=1$, the poles of $(c_1,\id)$ are the two objects of $c_1$.
Finally, $F_b(c_p)=B\amalg_{\partial c_k}c_k$ is formed along $b$ and the boundary inclusion $\Sigma^t(\partial c_p\to c_p)$, and $F_b(\id_{c_p})$ is the cobase change $c_k\to B\amalg_{\partial c_k}c_k$ of $b$.
This is $\At(B)$ (\lk{definition.3.3.1}{Definition\nobreakspace 3.3.1\null }).
\end{proof}

\begin{lemma}[Generators of iterated double-cones]
\label{lem:unival-idc-generators}
Let $(D^{(s)},C^{(s)},\beta^{(s)})$ be the iterated double-cones of \lk{construction.10.4.3}{Construction\nobreakspace 10.4.3\null }.
For $r\geq0$, let
\[
  h_r\colon\partial_{\mathrm{cat}}(C^{(r)})\longrightarrow C\longrightarrow C\mathop{\amalg}_{\partial_{\mathrm{cat}}(C^{(r)})}C\;\simeq\;\partial_{\mathrm{cat}}(C^{(r+1)})
\]
be the boundary functor of $C^{(r)}$ followed by the inclusion of either copy of~$C$ (\lk{section*.263}{Lemma\nobreakspace 3.1.12\null \nobreakspace\textup{{\textup  {(iii)}}\null }}, \lk{section*.278}{Theorem\nobreakspace 3.2.3\null \nobreakspace\textup{{\textup  {(iv)}}\null }}).
For every $s\geq0$ and every $0\leq j\leq m$, there is a pushout in $\Spa$,
\[
  \Gen_j\bigl(D^{(s)}\bigr)
  \;\simeq\;
  \Gen_j(Q)\mathop{\amalg}_{\Gen_j(\partial_{\mathrm{cat}}C)}\Gen_j\bigl(\partial_{\mathrm{cat}}(C^{(s)})\bigr),
\]
formed along the maps induced by $\beta^{-1}$ and by $h_{s-1}\circ\cdots\circ h_0$, with legs induced by $i^{(s)}$ and by $(\beta^{(s)})^{-1}$.
For every $m+1\leq j\leq m+s$, $\Gen_j(D^{(s)})$ is discrete of cardinality~$2$.
\end{lemma}
\begin{proof}[prf:unival-idc-generators]
We induct on $s\geq0$.
For $s=0$, the pushout reduces to $\Gen_j(Q)$, and there is nothing to prove in degrees above~$m$.
For the step from $s$ to $s+1$, the double-cone $D^{(s+1)}$ is $D^{(s)}$ with two copies of $C^{(s)}$ glued along $\partial_{\mathrm{cat}}(C^{(s)})$ and two cells of dimension $m+s+1$ attached (\lk{section*.277}{Theorem\nobreakspace 3.2.3\null \nobreakspace\textup{{\textup  {(iii)}}\null }}, \lk{definition.3.3.1}{Definition\nobreakspace 3.3.1\null }).
Since $\partial_{\mathrm{cat}}(C^{(s+1)})\simeq C^{(s)}\amalg_{\partial_{\mathrm{cat}}(C^{(s)})}C^{(s)}$ (\lk{section*.263}{Lemma\nobreakspace 3.1.12\null \nobreakspace\textup{{\textup  {(iii)}}\null }}), the space $\Gen_{m+s+1}(D^{(s+1)})$ is discrete of cardinality~$2$, and \lk{lemma.2.1.7}{Lemma\nobreakspace 2.1.7\null } gives a pushout
\[
  \Gen_j\bigl(D^{(s+1)}\bigr)
  \;\simeq\;
  \Gen_j\bigl(D^{(s)}\bigr)
  \mathop{\amalg}_{\Gen_j(\partial_{\mathrm{cat}}(C^{(s)}))}
  \Gen_j\bigl(\partial_{\mathrm{cat}}(C^{(s+1)})\bigr)
  \qquad(0\leq j\leq m+s)
\]
formed along the maps induced by $(\beta^{(s)})^{-1}$ and $h_s$, with second leg induced by $(\beta^{(s+1)})^{-1}$ (\lk{construction.10.4.3}{Construction\nobreakspace 10.4.3\null }).
For $0\leq j\leq m$, pasting it with the pushout of the induction hypothesis yields the pushout for $s+1$.
For $m+1\leq j\leq m+s$, we have $\Gen_j(C^{(s)})=\varnothing=\Gen_j(\partial_{\mathrm{cat}}(C^{(s)}))$, so $\Gen_j(D^{(s+1)})\simeq\Gen_j(D^{(s)})$ is discrete of cardinality~$2$.
\end{proof}

\begin{lemma}[Iterated double-cones localize to a point]
\label{lem:unival-idc-localization}
Let $(D^{(s)},S^{(s)})$ be as in \lk{construction.10.4.3}{Construction\nobreakspace 10.4.3\null }, where every generator in $\Gen_{>0}(Q)$ becomes invertible in $Q[S_0^{-1}]$ and the map $\pi_0\Gen_{>0}(\partial_{\mathrm{cat}}C)\to\pi_0\Gen_{>0}(C)$ is surjective.
Then $D^{(s)}[(S^{(s)})^{-1}]\simeq c_0$ for every $s\geq0$.
\end{lemma}
\begin{proof}[prf:unival-idc-localization]
By \lk{lemma.10.2.5}{Lemma\nobreakspace 10.2.5\null }, it suffices to show that every positive-dimensional generator of $D^{(s)}$ becomes invertible in $D^{(s)}[(S^{(s)})^{-1}]$.
The generators of dimension greater than $m$ lie in $S^{(s)}$ by definition.
The functor $Q\to D^{(s)}[(S^{(s)})^{-1}]$ induced by $i^{(s)}$ inverts $S_0$, so it factors through $Q[S_0^{-1}]$ (\lk{section*.1173}{Lemma\nobreakspace 10.2.3\null \nobreakspace\textup{{\textup  {(i)}}\null }}) and inverts every positive-dimensional generator of~$Q$.
It remains to show that $\pi_0\Gen_j(Q)\to\pi_0\Gen_j(D^{(s)})$ is surjective for $1\leq j\leq m$.

Fix $1\leq j\leq m$.
By the pushout of \lk{lemma.10.4.9}{Lemma\nobreakspace 10.4.9\null }, it suffices to show that $\pi_0\Gen_j(h_r)$ is surjective for every $r\geq0$.
Let $b_r\colon\partial_{\mathrm{cat}}(C^{(r)})\to C$ be the boundary functor of $C^{(r)}$.
The map $\pi_0\Gen_j(b_0)$ is surjective by hypothesis.
For $r\geq1$, the functor $b_r$ is the fold map of $C\amalg_{\partial_{\mathrm{cat}}(C^{(r-1)})}C$, and either inclusion of $C$ is a section of it, so $\pi_0\Gen_j(b_r)$ is surjective.
The two inclusions $C\to\partial_{\mathrm{cat}}(C^{(r+1)})$ are jointly surjective on $\pi_0\Gen_j$, since $\Gen_j$ preserves pushouts (\lk{lemma.2.1.7}{Lemma\nobreakspace 2.1.7\null }).
Both composites with $b_r$ are $h_r$.
Hence $\pi_0\Gen_j(h_r)$ is surjective.
\end{proof}

\begin{lemma}[Boundary generators surject onto walking cells]
\label{lem:unival-walking-cell-boundary-surjective}
For $C\in\{\walkingid^*c_1,\walkingid^*c_0\}$, the map $\pi_0\Gen_{>0}(\partial_{\mathrm{cat}}C)\to\pi_0\Gen_{>0}(C)$ is surjective.
\end{lemma}
\begin{proof}[prf:unival-walking-cell-boundary-surjective]
The underlying category of $\walkingid^*c_1$ is $c_1$, with one generating arrow, and $\partial_{\mathrm{cat}}(\walkingid^*c_1)\simeq\partial c_2$ has two generating arrows, both mapped to it.
The underlying category of $\walkingid^*c_0$ is $c_0$, which has no positive-dimensional generators.
\end{proof}

\needspace{7\baselineskip}
\begin{lemma}[The blister localizes to a point]
\label{lem:unival-blister-inverts}
Let $L\geq0$ and put $S_0:=\{e^-,e^+\}\cup\pi_0\Gen_2(\mathrm{Bl}_L^{(2)})$ (\lk{construction.10.4.4}{Construction\nobreakspace 10.4.4\null }).
\begin{enumerate}[label=\textup{(\roman*)}]
  \item\ilb{item:unival-blister-inverts-generators} Every generator in $\Gen_{>0}(\mathrm{Bl}_L^{(2)})$ becomes invertible in $\mathrm{Bl}_L^{(2)}[S_0^{-1}]$.
  \item\ilb{item:unival-blister-inverts-marking} For every $d\geq2$, $\mathrm{Bl}_L^{(d)}[(S_{\mathrm{Bl}}^{(d)})^{-1}]\simeq c_0$.
\end{enumerate}
\end{lemma}
\begin{proof}[prf:unival-blister-inverts]
\emph{Assertion~\lk{section*.1202}{\textup{{\textup  {(i)}}\null }}.}
In $\mathrm{Bl}_L^{(2)}[S_0^{-1}]$, the arrows $e^-\colon0\to2$ and $e^+\colon1\to3$ are invertible, and the invertible $2$-cells give equivalences
\[
  e^-\simeq b_0a_0,\qquad zb_L\simeq e^+,\qquad \ell\simeq ze^-,\qquad e^+a_L\simeq h,
\]
and $a_{i-1}\simeq a_i$ and $b_{i-1}\simeq b_i$ for every $1\leq i\leq L$.
Hence $(e^+)^{-1}zb_0\simeq(e^+)^{-1}zb_L\simeq\id_1$ and $b_0a_0(e^-)^{-1}\simeq\id_2$, so $b_0$ has a left and a right inverse and is invertible.
Consequently, for every $0\leq i\leq L$, the arrows $b_i\simeq b_0$ and $a_i\simeq a_0\simeq b_0^{-1}e^-$ are invertible, and so are $z\simeq e^+b_L^{-1}$, $\ell\simeq ze^-$, and $h\simeq e^+a_L$.

\emph{Assertion~\lk{section*.1203}{\textup{{\textup  {(ii)}}\null }}.}
Fix $d\geq2$, and let $S^{(d-2)}$ be the iterated set of inverted generators of \lk{construction.10.4.3}{Construction\nobreakspace 10.4.3\null } for $Q=\mathrm{Bl}_L^{(2)}$, $C=\walkingid^*c_1$, and $S_0$.
The category $\partial_{\mathrm{cat}}((\walkingid^{d-1})^*c_1)$ has no generators of dimension~$2$ (\lk{section*.1193}{Lemma\nobreakspace 10.4.7\null \nobreakspace\textup{{\textup  {(ii)}}\null }}), so $\Gen_2(\mathrm{Bl}_L^{(2)})\xrightarrow{\simeq}\Gen_2(\mathrm{Bl}_L^{(d)})$ by \lk{lemma.10.4.9}{Lemma\nobreakspace 10.4.9\null }.
Therefore $S^{(d-2)}=S_0\cup\bigcup_{j=3}^d\pi_0\Gen_j(\mathrm{Bl}_L^{(d)})=S_{\mathrm{Bl}}^{(d)}$, where $e^\pm$ also denote the images of these arrows in $\mathrm{Bl}_L^{(d)}$.
By \lk{section*.1202}{\textup{{\textup  {(i)}}\null }} and \lk{lemma.10.4.11}{Lemma\nobreakspace 10.4.11\null }, \lk{lemma.10.4.10}{Lemma\nobreakspace 10.4.10\null } applies.
\end{proof}

\begin{construction}[Local models]
\label{con:unival-local-models}
Let $d'\geq1$, $p\in\{0,1\}$, and $L\geq0$, with $L\geq1$ if $p=0$.
Write $[L+1]\in\Mol_1$ for the free $1$-molecule on the objects $\ell,O_1,\dots,O_L,h$ and the $L+1$ consecutive arrows, with boundary equivalence $\partial[L+1]\simeq\partial(\walkingid^*c_0)$ given by its endpoints $\ell,h$.
Define, using \lk{construction.10.4.3}{Construction\nobreakspace 10.4.3\null } and \lk{construction.10.4.4}{Construction\nobreakspace 10.4.4\null }:
\begin{enumerate}[label=\textup{(\alph*)}]
  \item if $p=0$: $D_0:=Y_L^{(d')}:=\mathrm{DC}_1^{(d'-1)}\bigl([L+1],\walkingid^*c_0\bigr)\in\Mol_{d'}$ and $S_0:=\pi_0\Gen_{>0}(D_0)$;
  \item if $p=1$: $D_0:=\mathrm{Bl}_L^{(d'+1)}\in\Mol_{d'+1}$ and $S_0:=S_{\mathrm{Bl}}^{(d'+1)}$.
\end{enumerate}
In both cases, put $E:=(\walkingid^{d'})^*c_p\in\Mol_{p+d'}$, and let $\beta_0:=\beta^{(d'-1)}\colon\partial D_0\xrightarrow{\simeq}\partial E$ be the boundary equivalence of \lk{construction.10.4.3}{Construction\nobreakspace 10.4.3\null }.
\end{construction}

\begin{lemma}[Local models]
\label{lem:unival-local-models}
Let $d'$, $p$, $L$, $D_0$, $E$, $S_0$, and $\beta_0$ be as in \lk{construction.10.4.13}{Construction\nobreakspace 10.4.13\null }.
\begin{enumerate}[label=\textup{(\roman*)}]
  \item\ilb{item:unival-local-models-poles} $D_0$ and $E$ lie in $\Mol_{p+d'}^{\natural}$, $\partial D_0$ and $\partial E$ lie in $\Mol^{\natural}(\partial c_{p+d'})$ (\lk{lemma.10.4.8}{Lemma\nobreakspace 10.4.8\null }), and the support inclusion $\partial D_0\inertto D_0$ is a monomorphism on every generator space.
  \item\ilb{item:unival-local-models-generators} $\Gen_j(\partial_{\mathrm{cat}}E)=\Gen_j(\partial c_p)$ for $j<p$, $\Gen_p(\partial_{\mathrm{cat}}E)\simeq\mathbb S^{d'-1}$, and $\Gen_j(\partial_{\mathrm{cat}}E)=\varnothing$ for $j>p$.
  The map $\Gen_p(\partial_{\mathrm{cat}}E)\to\Gen_p(D_0)$ induced by $\beta_0^{-1}$ and the support inclusion is a summand inclusion with image $\Gen_p^{\mathrm{ext}}(D_0)$ (\lk{construction.10.4.3}{Construction\nobreakspace 10.4.3\null }) and complement $G_{\mathrm{int}}$, where $G_{\mathrm{int}}=\{O_1,\dots,O_L\}$ if $p=0$ and $G_{\mathrm{int}}=\{e^-,e^+,z,a_0,\dots,a_L,b_0,\dots,b_L\}$ if $p=1$.
  For $p=1$, $\Gen_0(D_0)=\{0,1,2,3\}$ with poles $0,3$, and $\Gen_1^{\mathrm{ext}}(D_0)$ consists of arrows $0\to3$.
  For every $j>p$, $\Gen_j(D_0)$ is finite discrete.
  \item\ilb{item:unival-local-models-localization} The unique functor $\lambda\colon D_0[S_0^{-1}]\to c_0$ is an equivalence.
\end{enumerate}
\end{lemma}
\begin{proof}[prf:unival-local-models]
Write $Q_0:=[L+1]$ and $C:=\walkingid^*c_0$ if $p=0$, and $Q_0:=\mathrm{Bl}_L^{(2)}$ and $C:=\walkingid^*c_1$ if $p=1$.
Then $D_0=\mathrm{DC}^{(d'-1)}_{p+1}(Q_0,C)$ and $C^{(d'-1)}=E$ (\lk{construction.10.4.3}{Construction\nobreakspace 10.4.3\null }).

\emph{Step~1: generators of $\partial_{\mathrm{cat}}E$.}
The first assertion of~\lk{section*.1206}{\textup{{\textup  {(ii)}}\null }} is \lk{section*.1193}{Lemma\nobreakspace 10.4.7\null \nobreakspace\textup{{\textup  {(ii)}}\null }} for the $p$-atom $c_p=\At(\partial c_p)$ and $r=d'$.
For $p=1$, the category $\partial_{\mathrm{cat}}E$ is $\Sigma\mathbb S^{d'-1}$ (\lk{section*.1192}{Lemma\nobreakspace 10.4.7\null \nobreakspace\textup{{\textup  {(i)}}\null }}), whose generating arrows all run from the source pole to the target pole.

\emph{Step~2: generators of $D_0$ and the support inclusion.}
By \lk{lemma.10.4.9}{Lemma\nobreakspace 10.4.9\null }, for every $j\leq p+1$ there is a pushout
\[
  \Gen_j(D_0)\;\simeq\;\Gen_j(Q_0)\mathop{\amalg}_{\Gen_j(\partial_{\mathrm{cat}}C)}\Gen_j(\partial_{\mathrm{cat}}E),
\]
whose second leg is induced by $\beta_0^{-1}$ and the support inclusion.
For $p+1<j\leq p+d'$, the space $\Gen_j(D_0)$ is discrete with two elements, and it is empty for $j>p+d'$.
The maps $\Gen_j(\partial_{\mathrm{cat}}C)\to\Gen_j(Q_0)$ are summand inclusions:
\begin{enumerate}[label=\textup{(\alph*)}]
  \item for $p=0$, they send $\mathbb S^0$ to the endpoints $\ell,h$ of $[L+1]$, with complement $\{O_1,\dots,O_L\}$ in degree~$0$;
  \item for $p=1$, they send the objects and the two generating arrows of $\partial_{\mathrm{cat}}(\walkingid^*c_1)\simeq\partial c_2$ to the objects $0,3$ and the arrows $\ell,h$ of $\mathrm{Bl}_L^{(2)}$ (\lk{construction.10.4.4}{Construction\nobreakspace 10.4.4\null }), with complement $\{1,2\}$ in degree~$0$ and $G_{\mathrm{int}}$ in degree~$1$.
\end{enumerate}
Cobase changes of summand inclusions of spaces are summand inclusions with the same complement, and $\Gen_j(\partial_{\mathrm{cat}}E)$ is empty for $j>p$.
Hence the support inclusion $\partial D_0\inertto D_0$ is a monomorphism on every generator space, and $\Gen_p(D_0)\simeq\Gen_p(\partial_{\mathrm{cat}}E)\amalg G_{\mathrm{int}}$.
The image of $\Gen_p(\partial_{\mathrm{cat}}E)$ is a union of path components, so it is $\Gen_p^{\mathrm{ext}}(D_0)$.
For $p=1$, its elements are arrows $0\to3$ by Step~1.
The space $\Gen_{p+1}(D_0)\simeq\Gen_{p+1}(Q_0)$ is finite discrete by construction.
For $p=1$, the pushout in degree~$0$ is $\{0,1,2,3\}\amalg_{\{0,3\}}\{0,3\}$, and the poles of the mark are $0$ and~$3$.
This proves~\lk{section*.1206}{\textup{{\textup  {(ii)}}\null }}.

\emph{Step~3: poles.}
For $p=0$ there is nothing to prove.
For $p=1$, the poles of $D_0$ are the distinct points $0,3$ of the discrete space $\Gen_0(D_0)$, and the object spaces of $E$ and of $\partial_{\mathrm{cat}}E\simeq\partial_{\mathrm{cat}}D_0$ consist of the two poles.
With Step~2, this proves~\lk{section*.1205}{\textup{{\textup  {(i)}}\null }}.

\emph{Step~4: localization.}
For $p=1$, Assertion~\lk{section*.1207}{\textup{{\textup  {(iii)}}\null }} is \lk{section*.1203}{Lemma\nobreakspace 10.4.12\null \nobreakspace\textup{{\textup  {(ii)}}\null }}.
For $p=0$, put $T:=\pi_0\Gen_1([L+1])$.
Since $\Gen_1(\partial_{\mathrm{cat}}E)=\varnothing$, \lk{lemma.10.4.9}{Lemma\nobreakspace 10.4.9\null } gives $\Gen_1([L+1])\xrightarrow{\simeq}\Gen_1(D_0)$, so $S_0$ is the iterated set of inverted generators of \lk{construction.10.4.3}{Construction\nobreakspace 10.4.3\null } for~$T$.
Every positive-dimensional generator of $[L+1]$ lies in $T$, and \lk{lemma.10.4.11}{Lemma\nobreakspace 10.4.11\null } supplies the surjectivity hypothesis, so \lk{lemma.10.4.10}{Lemma\nobreakspace 10.4.10\null } gives $D_0[S_0^{-1}]\simeq c_0$.
\end{proof}

\section{Substitution at a generator}\label{sec:unival-substitution}

Let $\Gamma$ be a contractible component of $\Gen_k(A)$, where $A$ is an $n$-molecule and $0\leq k\leq n-1$.
By \lk{theorem.7.2.35}{Theorem\nobreakspace 7.2.35\null }, a point of $\Gamma$ determines an occurrence of the identity-extended atom $Q=(\walkingid^{n-k})^*C_\Gamma$ in $A$.
We replace $Q$ by a relative suspension $Q'$ of a local model (\lk{construction.10.5.1}{Construction\nobreakspace 10.5.1\null }).
The molecule $Q'$ has the same boundary as $Q$, and the same localization after its new generators are inverted (\lk{lemma.10.5.2}{Lemma\nobreakspace 10.5.2\null }).
Consequently, substituting $Q'$ for $Q$ changes the generators of $A$ but not the localization (\lk{lemma.10.5.6}{Lemma\nobreakspace 10.5.6\null }, \lk{corollary.10.5.7}{Corollary\nobreakspace 10.5.7\null }).

\begin{construction}[Replacement molecules]
\label{con:unival-replacement-molecule}
Let $n\geq1$, $0\leq k\leq n-1$, and $d':=n-k$, and let $C_\Gamma=\At(B_\Gamma)\in\Mol_k$ be a $k$-atom with profile $b\colon\partial c_k\actto B_\Gamma$ (\lk{definition.3.3.1}{Definition\nobreakspace 3.3.1\null }).
Let $p\in\{0,1\}$ with $p\leq k$, put $t:=k-p$, let $L\geq0$ with $L\geq1$ if $p=0$, and let $D_0$, $E$, $S_0$, and $\beta_0$ be as in \lk{construction.10.4.13}{Construction\nobreakspace 10.4.13\null }.
Using the relative suspension $F_b$ of \lk{lemma.10.4.8}{Lemma\nobreakspace 10.4.8\null }, which applies to $D_0$ by \lk{section*.1205}{Lemma\nobreakspace 10.4.14\null \nobreakspace\textup{{\textup  {(i)}}\null }}, set
\[
  Q:=(\walkingid^{d'})^*C_\Gamma\in\Mol_n,
  \qquad
  Q':=F_b(D_0)\in\Mol_n.
\]
Let $S_{\mathrm{new}}\subseteq\pi_0\Gen_{>0}(Q')$ and $\Gen_k^{\mathrm{ext}}(Q')\subseteq\Gen_k(Q')$ be the images of $S_0$ and of $\Gen_p^{\mathrm{ext}}(D_0)$ (\lk{construction.10.4.3}{Construction\nobreakspace 10.4.3\null }) under the generator equivalence of \lk{section*.1195}{Lemma\nobreakspace 10.4.8\null \nobreakspace\textup{{\textup  {(i)}}\null }}.
For $p=1$, write $e^\pm\in\Gen_k(Q')$ for the images $\iota_{D_0}\circ\Sigma^{k-1}(e^\pm)$ of $e^\pm\in\Gen_1(D_0)$.
\end{construction}

\needspace{9\baselineskip}
\begin{lemma}[The replacement molecule]
\label{lem:unival-replacement-molecule}
In the setting of \lk{construction.10.5.1}{Construction\nobreakspace 10.5.1\null }:
\begin{enumerate}[label=\textup{(\roman*)}]
  \item\ilb{item:unival-replacement-molecule-boundary} $Q\simeq F_b(E)$, and there is a boundary equivalence $\beta'\colon\partial Q'\xrightarrow{\simeq}\partial Q$ in $\partial\Mol_n$ that is $F_b(\beta_0)$ under the identifications $\partial Q'\simeq F_b(\partial D_0)$ and $\partial Q\simeq F_b(\partial E)$.
  \item\ilb{item:unival-replacement-molecule-generators} For $0\leq j<t$, the map $\Gen_j(B_\Gamma)\to\Gen_j(Q')$ is an equivalence, and for $p=1$,
  \[
    \Gen_{k-1}(Q')\;\simeq\;\Gen_{k-1}(B_\Gamma)\amalg\bigl\{\iota_{D_0}\Sigma^{k-1}(1),\iota_{D_0}\Sigma^{k-1}(2)\bigr\}.
  \]
  In degree $k$, $\Gen_k(Q')\simeq\Gen_k^{\mathrm{ext}}(Q')\amalg G_{\mathrm{int}}$ with $G_{\mathrm{int}}$ as in \lk{section*.1206}{Lemma\nobreakspace 10.4.14\null \nobreakspace\textup{{\textup  {(ii)}}\null }}, and the map induced by $(\beta')^{-1}$ and the support inclusion factors as
  \[
    \Gen_k(\partial_{\mathrm{cat}}Q)\;\simeq\;\mathbb S^{d'-1}\xrightarrow{\;\simeq\;}\Gen_k^{\mathrm{ext}}(Q')\hookrightarrow\Gen_k(Q').
  \]
  For $j>k$, $\Gen_j(Q')$ is finite discrete.
  \item\ilb{item:unival-replacement-molecule-comparison} Let $S_B\subseteq\pi_0\Gen_{>0}(B_\Gamma)$, regarded as a family of cells of $Q$ and $Q'$ via $B_\Gamma\to F_b(-)$.
  Put $S_Q:=S_B$ if $p=0$ and $S_Q:=S_B\cup\{\Gamma\}$ if $p=1$, where $\Gamma$ denotes the top cell of $C_\Gamma$.
  Then $F_b(\lambda)$ (\lk{section*.1207}{Lemma\nobreakspace 10.4.14\null \nobreakspace\textup{{\textup  {(iii)}}\null }}) induces an equivalence under $B_\Gamma[S_B^{-1}]$,
  \[
    \phi_0\colon Q'\bigl[(S_B\cup S_{\mathrm{new}})^{-1}\bigr]\xrightarrow{\;\simeq\;}Q\bigl[S_Q^{-1}\bigr]\;\simeq\;B_\Gamma\bigl[S_B^{-1}\bigr]\mathop{\amalg}_{\partial c_k}c_t,
  \]
  where $\partial c_k\to c_t$ is $\Sigma^t(\partial c_p\to c_0)$.
  Under $B_\Gamma$, it identifies the localized mark and boundary functor of $Q'$ with those of $Q$: there is a homotopy under $B_\Gamma$ between the two functors $c_n\amalg_{\partial c_n}\partial_{\mathrm{cat}}Q'\to Q[S_Q^{-1}]$ that they define through $\phi_0$ and through $c_n\amalg_{\partial c_n}\beta'$.
\end{enumerate}
\end{lemma}
\begin{proof}[prf:unival-replacement-molecule]
For a molecule $M$, write $m_M$ for its mark and $j_M\colon\partial_{\mathrm{cat}}M\to M$ for its support inclusion.

\emph{Assertion~\lk{section*.1209}{\textup{{\textup  {(i)}}\null }}.}
By \lk{section*.1197}{Lemma\nobreakspace 10.4.8\null \nobreakspace\textup{{\textup  {(iii)}}\null }}, $F_b(E)=F_b((\walkingid^{d'})^*c_p)\simeq(\walkingid^{d'})^*\At(B_\Gamma)=Q$.
By \lk{section*.1205}{Lemma\nobreakspace 10.4.14\null \nobreakspace\textup{{\textup  {(i)}}\null }} and \lk{section*.1196}{Lemma\nobreakspace 10.4.8\null \nobreakspace\textup{{\textup  {(ii)}}\null }}, $\partial Q'\simeq F_b(\partial D_0)$, and $F_b(\beta_0)\colon F_b(\partial D_0)\xrightarrow{\simeq}F_b(\partial E)$ is an equivalence in $\partial\Mol_n$ by \lk{section*.1195}{Lemma\nobreakspace 10.4.8\null \nobreakspace\textup{{\textup  {(i)}}\null }}.
The boundary functor $j_E$ is not a monomorphism on generators, so we identify $\partial Q$ as follows.
By \lk{section*.1192}{Lemma\nobreakspace 10.4.7\null \nobreakspace\textup{{\textup  {(i)}}\null }} at $C_\Gamma$ (and, for $p=1$, also at $c_1$, using $\Sigma^{k-1}\Sigma=\Sigma^k$ and pushout pasting), $F_b(j_E)$ is identified with $j_Q$, which is inert.
Restricting $F_b(m_E)$ along $\partial c_n\simeq\Sigma^t\partial c_{p+d'}$ and using naturality of $\iota$ gives $F_b(m_E)|_{\partial c_n}\simeq F_b(j_E)\circ F_b(m_{\partial E})$, with $F_b(m_{\partial E})$ active (\lk{section*.1195}{Lemma\nobreakspace 10.4.8\null \nobreakspace\textup{{\textup  {(i)}}\null }}).
Hence \lk{section*.88}{Proposition\nobreakspace 1.2.15\null \nobreakspace\textup{{\textup  {(vi)}}\null }} gives $\partial Q\simeq F_b(\partial E)$ in $\partial\Mol_n$.
Put $\beta':=F_b(\beta_0)$ under these identifications.

\emph{Assertion~\lk{section*.1210}{\textup{{\textup  {(ii)}}\null }}.}
We have $\Gen_j(B_\Gamma)=\varnothing$ for $j\geq k$ and $\Gen_p(\partial c_p)=\varnothing$.
The generator formula of \lk{section*.1195}{Lemma\nobreakspace 10.4.8\null \nobreakspace\textup{{\textup  {(i)}}\null }} for $D_0$ and \lk{section*.1206}{Lemma\nobreakspace 10.4.14\null \nobreakspace\textup{{\textup  {(ii)}}\null }} therefore give the generators of $Q'$:
\begin{enumerate}[label=\textup{(\alph*)}]
  \item for $p=1$, $\Gen_0(D_0)\setminus\Gen_0(\partial c_1)=\{1,2\}$ shifts to degree $k-1$;
  \item $\Gen_p(D_0)\simeq\Gen_p^{\mathrm{ext}}(D_0)\amalg G_{\mathrm{int}}$ shifts to $\Gen_k^{\mathrm{ext}}(Q')\amalg G_{\mathrm{int}}$ in degree~$k$;
  \item for $j>k$, $\Gen_{j-t}(D_0)$ is finite discrete.
\end{enumerate}
By~\lk{section*.1209}{\textup{{\textup  {(i)}}\null }}, the functor $F_b(j_{D_0}\circ\beta_0^{-1})$ induces the map $\Gen_k(\partial_{\mathrm{cat}}Q)\to\Gen_k(Q')$.
Here $F_b(j_{D_0})$ is inert (\lk{section*.1196}{Lemma\nobreakspace 10.4.8\null \nobreakspace\textup{{\textup  {(ii)}}\null }}).
An inert functor $f$ between free categories acts on generators by $e\mapsto f\circ e$ (\lk{theorem.2.6.2}{Theorem\nobreakspace 2.6.2\null }), and $F_b(f)\circ\iota_X\circ\Sigma^te=\iota_Y\circ\Sigma^t(f\circ e)$ by naturality of $\iota$.
Hence this map is the shift of $\Gen_p(\partial_{\mathrm{cat}}E)\simeq\mathbb S^{d'-1}\to\Gen_p(D_0)$, which is an equivalence onto $\Gen_p^{\mathrm{ext}}(D_0)$ (\lk{section*.1206}{Lemma\nobreakspace 10.4.14\null \nobreakspace\textup{{\textup  {(ii)}}\null }}).

\emph{Assertion~\lk{section*.1211}{\textup{{\textup  {(iii)}}\null }}, Step~1: the localizations.}
For $Y\in(\Catn{p+d'})_{\partial c_p/}$ and a family $S$ of positive-dimensional cells of $Y$, \lk{section*.1189}{Lemma\nobreakspace 10.4.6\null \nobreakspace\textup{{\textup  {(ii)}}\null }} gives $F_b(Y[S^{-1}])\simeq F_b(Y)[(\iota_Y\Sigma^tS)^{-1}]$ under $F_b(Y)$, and inverting $S_B$ commutes with this by \lk{section*.1174}{Lemma\nobreakspace 10.2.3\null \nobreakspace\textup{{\textup  {(ii)}}\null }}.
Hence
\[
  Q'\bigl[(S_B\cup S_{\mathrm{new}})^{-1}\bigr]\simeq F_b\bigl(D_0[S_0^{-1}]\bigr)\bigl[S_B^{-1}\bigr].
\]
For $p=0$, we have $Q=F_b(c_0)$.
For $p=1$, the top cell of $C_\Gamma$ is $\iota_{c_1}\circ\Sigma^{k-1}$ of the generating arrow of $c_1$ (\lk{section*.1197}{Lemma\nobreakspace 10.4.8\null \nobreakspace\textup{{\textup  {(iii)}}\null }}), and inverting this arrow turns $c_1$ into $c_0$ (\lk{definition.10.2.2}{Definition\nobreakspace 10.2.2\null }).
In both cases, $Q[S_Q^{-1}]\simeq F_b(c_0)[S_B^{-1}]$, which is $B_\Gamma[S_B^{-1}]\amalg_{\partial c_k}c_t$ by \lk{lemma.10.2.4}{Lemma\nobreakspace 10.2.4\null }.
Let $\phi_0$ be $F_b(\lambda)[S_B^{-1}]$ under these equivalences.
It is an equivalence under $B_\Gamma[S_B^{-1}]$ by \lk{section*.1207}{Lemma\nobreakspace 10.4.14\null \nobreakspace\textup{{\textup  {(iii)}}\null }}.

\emph{Step~2: the marks and boundaries.}
Put $Z:=c_{p+d'}\amalg_{\partial c_{p+d'}}\partial_{\mathrm{cat}}D_0$.
The mark and boundary functor of $D_0$, followed by $D_0\to D_0[S_0^{-1}]\xrightarrow{\lambda}c_0$, define a functor $Z\to c_0$ under $\partial c_p$.
The mark and boundary functor of $E$, precomposed with $c_{p+d'}\amalg_{\partial c_{p+d'}}\beta_0$ and followed by $E\to c_0$, define another.
Since $c_0$ is terminal in $\Catn{p+d'}$ (\lk{section*.74}{Lemma\nobreakspace 1.1.29\null \nobreakspace\textup{{\textup  {(v)}}\null }}), the space of functors $Z\to c_0$ under $\partial c_p$ is contractible, and the two functors are homotopic under $\partial c_p$.
Applying $F_b$ gives a homotopy under $F_b(\partial c_p)=B_\Gamma$.
Because $\Sigma^t$ and cobase change along $b$ preserve pushouts (\lk{lemma.4.1.7}{Lemma\nobreakspace 4.1.7\null }), pushout pasting and~\lk{section*.1209}{\textup{{\textup  {(i)}}\null }} give $F_b(Z)\simeq c_n\amalg_{\partial c_n}\partial_{\mathrm{cat}}Q'$ under $B_\Gamma$, and identify $F_b(m_{D_0})$, $F_b(j_{D_0})$, $F_b(m_E)$, $F_b(j_E)$, and $F_b(\beta_0)$ with $m_{Q'}$, $j_{Q'}$, $m_Q$, $j_Q$, and $\beta'$.
Inverting $S_B$ yields the asserted homotopy.
\end{proof}

\begin{notation}[Substitution pushout data]
\label{not:unival-substitution-data}
For a substitution span $\xi=(S_{\mathrm{ctx}}\xleftarrow{u_{\mathrm{ctx}}}A_B\xrightarrow{t}Q)\in\SubSpan_n$ (\lk{definition.7.1.3}{Definition\nobreakspace 7.1.3\null }, \lk{definition.7.1.4}{Definition\nobreakspace 7.1.4\null }), we write
\[
  B_\xi:=A_{B,<n},
  \qquad
  D_\xi:=S_{\mathrm{ctx}}^-,
  \qquad
  \subst(\xi)\;\simeq\;D_\xi\mathop{\amalg}_{B_\xi}Q
\]
(\lk{construction.7.1.7}{Construction\nobreakspace 7.1.7\null }, \lk{proposition.7.1.8}{Proposition\nobreakspace 7.1.8\null }).
\end{notation}

\begin{lemma}[Contractible cofibres of spheres in low-dimensional CW complexes]
\label{lem:unival-sphere-cone-contractible}
Let $m\geq0$, let $X\in\Spa$ have the homotopy type of a finite CW complex of dimension at most~$m$, and let $f\colon\mathbb S^m\to X$ be a map of spaces such that $X\amalg_{\mathbb S^m}\ast\simeq\ast$.
Then $f$ is an equivalence.
\end{lemma}
\begin{proof}[prf:unival-sphere-cone-contractible]
We may assume that $X$ is a finite CW complex of dimension at most~$m$.
\begin{enumerate}[label=\textup{(\alph*)}]
  \item For $m=0$, $X$ is a finite discrete set, and $X\amalg_{\mathbb S^0}\ast\simeq\ast$ is the graph obtained by joining $f(-)$ and $f(+)$ by a single edge.
  Contractibility forces $\abs{X}=2$ and $f(-)\neq f(+)$, so $f$ is a bijection.
  \item For $m=1$, $X$ is a finite graph, and it is connected because $X\amalg_{\mathbb S^1}\ast$ is.
  The cofibre homology sequence gives $H_1(f)\colon H_1(\mathbb S^1;\Z)\xrightarrow{\cong}H_1(X;\Z)$.
  Hence $X\simeq\mathbb S^1$ and $f$ has degree $\pm1$, so $f$ is an equivalence.
  \item For $m\geq2$, the contractible cofibre forces $X$ to be connected, and Seifert--van Kampen gives $\pi_1(X)=0$ since $\mathbb S^m$ is simply connected.
  The cofibre sequence shows that $f$ induces an isomorphism on integral homology, so $f$ is an equivalence by \lk{proposition.A.10.7}{Proposition\nobreakspace A.10.7\null }. \qedhere
\end{enumerate}
\end{proof}

\begin{lemma}[Exterior of a generating occurrence]
\label{lem:unival-occurrence-exterior}
Let $n\geq1$, let $P\in\Mol_n$, let $0\leq k<n$, and let $e\in\Gen_k(P)$ lie in a path component $\Gamma\subseteq\Gen_k(P)$.
Let $(\xi,\theta)\in\Occ(P)$ be an occurrence of $(\walkingid^{n-k})^*\gamma(e)$ (\lk{definition.7.1.21}{Definition\nobreakspace 7.1.21\null }, \lk{theorem.7.2.35}{Theorem\nobreakspace 7.2.35\null }), with substitution span $\xi=(S_{\mathrm{ctx}}\xleftarrow{u_{\mathrm{ctx}}}A_B\xrightarrow{t}Q)$ and pushout data $B_\xi,D_\xi$ (\lk{notation.10.5.3}{Notation\nobreakspace 10.5.3\null }), so that $P\simeq D_\xi\amalg_{B_\xi}Q$.
Here $Q=(\walkingid^{n-k})^*C_\Gamma$ for the $k$-atomic support $C_\Gamma=\At(B_\Gamma)$ of $\gamma(e)$ (\lk{section*.657}{Proposition\nobreakspace 7.1.22\null \nobreakspace\textup{{\textup  {(i)}}\null }}, \lk{proposition.3.3.4}{Proposition\nobreakspace 3.3.4\null }).
Set $D_\Gamma:=\Gen_k(D_\xi)\times_{\Gen_k(P)}\Gamma$.
Then:
\begin{enumerate}[label=\textup{(\roman*)}]
  \item\ilb{item:unival-occurrence-exterior-away-from-component} for every $j\neq k$, $\Gen_j(D_\xi)\xrightarrow{\simeq}\Gen_j(P)$ is an equivalence, and in degree $k$ the restriction $\Gen_k(D_\xi)\setminus D_\Gamma\xrightarrow{\simeq}\Gen_k(P)\setminus\Gamma$ is an equivalence;
  \item\ilb{item:unival-occurrence-exterior-boundary-sphere} $\Gen_k(B_\xi)\simeq\mathbb S^{n-k-1}$, and if $\Gamma$ is contractible, then the map $\Gen_k(B_\xi)\to D_\Gamma$ is an equivalence.
\end{enumerate}
\end{lemma}
\begin{proof}[prf:unival-occurrence-exterior]
Since $B_\xi\simeq\partial_{\mathrm{cat}}((\walkingid^{n-k})^*C_\Gamma)$, \lk{section*.1193}{Lemma\nobreakspace 10.4.7\null \nobreakspace\textup{{\textup  {(ii)}}\null }} at $r=n-k$ gives
\begin{equations*}[rL1l]
  \Gen_j(B_\xi)&\xrightarrow{\;\simeq\;}\Gen_j(Q) & (0\leq j<k),\\
  \Gen_k(B_\xi)&\;\simeq\;\mathbb S^{n-k-1}, & \\
  \Gen_j(B_\xi)&\;=\;\varnothing\;=\;\Gen_j(Q) & (j>k).
\end{equations*}
Hence \lk{proposition.7.1.8}{Proposition\nobreakspace 7.1.8\null } and \lk{lemma.2.1.7}{Lemma\nobreakspace 2.1.7\null } give $\Gen_j(D_\xi)\xrightarrow{\simeq}\Gen_j(P)$ for every $j\neq k$, together with a pushout in $\Spa$,
\[
  \Gen_k(P)\;\simeq\;\Gen_k(D_\xi)\mathop{\amalg}_{\mathbb S^{n-k-1}}\ast,
\]
that sends $\ast=\Gen_k(Q)$ to $e\in\Gamma$.
Split this pushout over the two values of the characteristic map $\Gen_k(P)\to\{0,1\}$ of~$\Gamma$.
The sphere maps to the value~$1$, so the part over $0$ is the equivalence $\Gen_k(D_\xi)\setminus D_\Gamma\xrightarrow{\simeq}\Gen_k(P)\setminus\Gamma$, and the part over $1$ is $\Gamma\simeq D_\Gamma\amalg_{\mathbb S^{n-k-1}}\ast$.
This proves \lk{section*.1214}{\textup{{\textup  {(i)}}\null }}.

Now assume that $\Gamma$ is contractible, and put $m:=n-k-1\geq0$.
Because $k<n$, deleting one top generator from $S_{\mathrm{ctx}}$ (\lk{construction.7.1.7}{Construction\nobreakspace 7.1.7\null }) leaves $\Gen_k(D_\xi)=\Gen_k(S_{\mathrm{ctx}})$.
By \lk{section*.321}{Theorem\nobreakspace 3.4.7\null \nobreakspace\textup{{\textup  {(i)}}\null }}, the union of components $D_\Gamma$ has the homotopy type of a finite CW complex of dimension at most~$m$.
By \lk{lemma.10.5.4}{Lemma\nobreakspace 10.5.4\null }, the map $\mathbb S^m\simeq\Gen_k(B_\xi)\to D_\Gamma$ is an equivalence.
This proves \lk{section*.1215}{\textup{{\textup  {(ii)}}\null }}.
\end{proof}

\begin{lemma}[Gluing localized occurrences]
\label{lem:unival-marked-occurrence-gluing}
Let $n\geq1$, and let $\xi=(S_{\mathrm{ctx}}\xleftarrow{u_{\mathrm{ctx}}}A_B\xrightarrow{t}Q)$ and $\xi'=(S_{\mathrm{ctx}}\xleftarrow{u_{\mathrm{ctx}}}A_B\xrightarrow{t'}Q')$ be substitution spans in $\SubSpan_n$ sharing the left leg $u_{\mathrm{ctx}}$.
Put $B:=B_\xi$, $D:=D_\xi$, $P:=\subst(\xi)\simeq D\amalg_B Q$, and $P':=\subst(\xi')\simeq D\amalg_B Q'$ (\lk{notation.10.5.3}{Notation\nobreakspace 10.5.3\null }).
Let $S_D$, $S_B$, $S_Q$, and $S_{Q'}$ be families of positive-dimensional cells of $D$, $B$, $Q$, and $Q'$ such that every cell of $S_B$ maps into the path component of a cell of $S_D$, of $S_Q$, and of $S_{Q'}$, respectively.
Let $S_P$ be the family of cells of $P$ given by $S_D$ and $S_Q$, and let $S_{P'}$ be the family of cells of $P'$ given by $S_D$ and $S_{Q'}$.
By \lk{lemma.10.2.4}{Lemma\nobreakspace 10.2.4\null }, every equivalence $\phi\colon Q'[S_{Q'}^{-1}]\xrightarrow{\simeq}Q[S_Q^{-1}]$ under $B[S_B^{-1}]$ glues with $\id_{D[S_D^{-1}]}$ to an equivalence
\[
  \Phi:=\id_{D[S_D^{-1}]}\mathop{\amalg}_{B[S_B^{-1}]}\phi
  \colon P'\bigl[S_{P'}^{-1}\bigr]\xrightarrow{\;\simeq\;}P\bigl[S_P^{-1}\bigr].
\]
If $\phi$ identifies the localized marks $c_n\to Q'[S_{Q'}^{-1}]$ and $c_n\to Q[S_Q^{-1}]$ under $\partial c_n\to B[S_B^{-1}]$, then $\Phi$ identifies the localized marks $c_n\to P'[S_{P'}^{-1}]$ and $c_n\to P[S_P^{-1}]$.
Consequently, for every $T\in\Catn{n}$ and every functor $u\colon P[S_P^{-1}]\to T$ whose composite with $P\to P[S_P^{-1}]$ is active, the composite
\[
  P'\longrightarrow P'\bigl[S_{P'}^{-1}\bigr]\xrightarrow{\;\Phi\;}P\bigl[S_P^{-1}\bigr]\xrightarrow{\;u\;}T
\]
is active.
\end{lemma}
\begin{proof}[prf:unival-marked-occurrence-gluing]
We have $A_B=\At(\partial Q)\simeq B\amalg_{\partial c_n}c_n$ (\lk{definition.3.3.1}{Definition\nobreakspace 3.3.1\null }) and $S_{\mathrm{ctx}}\simeq D\amalg_B A_B$ (\lk{proposition.7.1.8}{Proposition\nobreakspace 7.1.8\null }).
By \lk{section*.636}{Proposition\nobreakspace 7.1.10\null \nobreakspace\textup{{\textup  {(iii)}}\null }} and the hypothesis on $\phi$, the two composites from $A_B$ into $P[S_P^{-1}]$,
\[
  A_B\xrightarrow{\;t\;}Q\longrightarrow P\longrightarrow P\bigl[S_P^{-1}\bigr]
  \qquad\text{and}\qquad
  A_B\xrightarrow{\;t'\;}Q'\longrightarrow P'\longrightarrow P'\bigl[S_{P'}^{-1}\bigr]\xrightarrow{\;\Phi\;}P\bigl[S_P^{-1}\bigr],
\]
are homotopic under $B$.
Gluing with $\id_D$ therefore identifies the two composites from $S_{\mathrm{ctx}}$ into $P[S_P^{-1}]$,
\[
  S_{\mathrm{ctx}}\xrightarrow{\;j_\xi\;}P\longrightarrow P\bigl[S_P^{-1}\bigr]
  \qquad\text{and}\qquad
  S_{\mathrm{ctx}}\xrightarrow{\;j_{\xi'}\;}P'\longrightarrow P'\bigl[S_{P'}^{-1}\bigr]\xrightarrow{\;\Phi\;}P\bigl[S_P^{-1}\bigr].
\]
Evaluating at the active mark $s\colon c_n\actto S_{\mathrm{ctx}}$ identifies the localized marks of $P$ and $P'$ (\lk{section*.634}{Proposition\nobreakspace 7.1.10\null \nobreakspace\textup{{\textup  {(i)}}\null }}).
Hence if $r\colon P\to P[S_P^{-1}]\xrightarrow{u}T$ is active, then the composite $r'\colon P'\to P'[S_{P'}^{-1}]\xrightarrow{\Phi}P[S_P^{-1}]\xrightarrow{u}T$ satisfies $r'\circ j_{\xi'}(s)\simeq r\circ j_\xi(s)\in\Act$, so $r'\in\Act$ by left cancellation (\lk{section*.86}{Proposition\nobreakspace 1.2.15\null \nobreakspace\textup{{\textup  {(iv)}}\null }}).
\end{proof}

\begin{corollary}[Inversion of the exterior]
\label{cor:unival-exterior-inversion}
Let $1\leq k<n$, let $P\in\Mol_n$, let $\Gamma\subseteq\Gen_k(P)$ be a contractible path component with substitution span $\xi=(S_{\mathrm{ctx}}\xleftarrow{u_{\mathrm{ctx}}}A_B\xrightarrow{t}Q)$, $B_\xi$, $D_\xi$, and $D_\Gamma$ as in \lk{lemma.10.5.5}{Lemma\nobreakspace 10.5.5\null }, and let $\xi'=(S_{\mathrm{ctx}}\xleftarrow{u_{\mathrm{ctx}}}A_B\xrightarrow{t'}Q')\in\SubSpan_n$ share the left leg $u_{\mathrm{ctx}}$, with $P':=\subst(\xi')\simeq D_\xi\amalg_{B_\xi}Q'$ (\lk{notation.10.5.3}{Notation\nobreakspace 10.5.3\null }).
Let $S'\subseteq\pi_0\Gen_{>0}(P')$, and let $S'|_{Q'}\subseteq\pi_0\Gen_{>0}(Q')$ be its preimage.
Assume that every cell in the image of $\Gen_k(B_\xi)\to\Map(c_k,Q')$ becomes invertible in $Q'[(S'|_{Q'})^{-1}]$.
Then every generator in $D_\Gamma\subseteq\Gen_k(D_\xi)$ becomes invertible in $P'[(S')^{-1}]$, and
\[
  P'\bigl[(S')^{-1}\bigr]\xrightarrow{\;\simeq\;}P'\bigl[(S'\cup\pi_0 D_\Gamma)^{-1}\bigr],
\]
where $\pi_0D_\Gamma$ also denotes its image in $\pi_0\Gen_k(P')$.
\end{corollary}
\begin{proof}[prf:unival-exterior-inversion]
By \lk{section*.1215}{Lemma\nobreakspace 10.5.5\null \nobreakspace\textup{{\textup  {(ii)}}\null }}, $\Gen_k(B_\xi)\xrightarrow{\simeq}D_\Gamma$ is an equivalence.
In $P'=D_\xi\amalg_{B_\xi}Q'$, the composite $\Gen_k(B_\xi)\xrightarrow{\simeq}D_\Gamma\to\Map(c_k,P')$ agrees with $\Gen_k(B_\xi)\to\Map(c_k,Q')\to\Map(c_k,P')$, and the cells in its image become invertible in $P'[(S')^{-1}]$ by hypothesis.
Hence every generator in $D_\Gamma$ becomes invertible in $P'[(S')^{-1}]$, and \lk{lemma.10.2.3}{Lemma\nobreakspace 10.2.3\null } yields the asserted equivalence.
\end{proof}

\section{Descent through the levels of a flag}\label{sec:unival-descent}

To show that localization presentations suffice to compute the completion, we show that the constant functor $\const_\ast$ on $\Res_{\Luniv}(X)$ is built from the functors corepresented by localization presentations under countable colimits and retracts.
We describe maps from a localization presentation into a roof one level at a time, and at each level one generator at a time.
A \v{C}ech resolution removes a generator at the cost of adding parallel copies of it (\lk{lemma.10.6.8}{Lemma\nobreakspace 10.6.8\null }).
Substituting the replacement molecule realizes these copies inside a new localization presentation (\lk{lemma.10.6.12}{Lemma\nobreakspace 10.6.12\null }).

\begin{definition}[Weight of a flag]
\label{def:unival-flag-weight}
Let $n\geq1$ and $X\in\Mol_n$.
For $0\leq m\leq n-1$ and a flag $R\in\fCatn{n}$, write $R_{\leq m}:=(R_0\to\cdots\to R_m)\in\fCatn{m}$ for its truncation.
In particular, $(X_{\leq\bullet})_{\leq m}=(X_{\leq m})_{\leq\bullet}$, and for a roof $(R,\nu)\in\Res_{\Luniv}(X)$, $R_{\leq m}$ lies over $(X_{\leq m})_{\leq\bullet}$ by $\nu_{\leq m}$.
The \emph{weight} of an object $Q$ of $(\fCatn{m})_{/(X_{\leq m})_{\leq\bullet}}$ is the functor
\[
  w_Q\colon\Res_{\Luniv}(X)\longrightarrow\Spa,
  \qquad
  w_Q(R,\nu):=\Map_{(\fCatn{m})_{/(X_{\leq m})_{\leq\bullet}}}(Q,R_{\leq m}).
\]
For $m=-1$, we write $w_{Q_{\leq-1}}:=\const_\ast$ for every flag $Q$ over $X_{\leq\bullet}$.
\end{definition}

\begin{definition}[Resolved weights]
\label{def:unival-resolved-weights}
Let $n\geq1$ and $X\in\Mol_n$.
The category of \emph{resolved weights} $\mathcal W^{\mathrm{res}}_X\hookrightarrow\Fun(\Res_{\Luniv}(X),\Spa)$ is the smallest full subcategory that contains the functors $\Map_{\Res_{\Luniv}(X)}(P_{A,S},-)$ for all localization presentations $(r,S)\in\Res_{\mathrm{loc}}(X)$ (\lk{definition.10.3.1}{Definition\nobreakspace 10.3.1\null }) and is closed under countable colimits and retracts.
\end{definition}

\begin{definition}[$m$-finite localization presentations]
\label{def:unival-m-finite-presentation}
Let $n\geq1$, let $X\in\Mol_n$, and let $-1\leq m\leq n-1$.
A localization presentation $(r\colon A\actto X,S)$ of $X$ (\lk{definition.10.3.1}{Definition\nobreakspace 10.3.1\null }) is \emph{$m$-finite} if $\Gen_j(A)$ is finite discrete for every $j>m$ and every component in $S$ is contractible.
\end{definition}

\begin{lemma}[Slice retraction]
\label{lem:unival-slice-retraction}
Let $\mathcal A$ be an $\infty$-category, let $Z\in\mathcal A$, and let $(q,\alpha)\colon(U,f)\to(V,g)$ be a morphism in $\mathcal A_{/Z}$, given by a map $q\colon U\to V$ and a homotopy $\alpha\colon g\circ q\simeq f$.
If $q$ admits a section $(s,\beta\colon q\circ s\simeq\id_V)$ in $\mathcal A$, then $(q,\alpha)$ admits a section in $\mathcal A_{/Z}$.
In particular, $(V,g)$ is a retract of $(U,f)$ in $\mathcal A_{/Z}$.
\end{lemma}
\begin{proof}[prf:unival-slice-retraction]
The mapping space from $(V,g)$ to $(U,f)$ is the fibre of $f_*\colon\Map_{\mathcal A}(V,U)\to\Map_{\mathcal A}(V,Z)$ over $g$ \cite[{dual of Corollary~4.6.8.18, \href{https://kerodon.net/tag/02R3}{Tag\nobreakspace 02R3}}]{Lur18}.
Use the point of this fibre given by $s$ and the path
\[
  f\circ s\xrightarrow{(\alpha s)^{-1}}g\circ q\circ s\xrightarrow{g\beta}g .
\]
Composing with $(q,\alpha)$ gives $q\circ s$ and the path $g\beta$ to $g$ after cancelling $\alpha s$ with its inverse.
The path $\beta$ then identifies this point with the identity in the fibre defining $\Map_{\mathcal A_{/Z}}((V,g),(V,g))$.
\end{proof}

\begin{lemma}[Realization of \v{C}ech-power weights]
\label{lem:unival-cech-weight-realization}
Let $\mathcal R$ be an $\infty$-category small in $\mathcal U_1$ (\lk{convention.1.1.1}{Convention\nobreakspace 1.1.1\null }), let $W\in\Fun(\mathcal R,\Spa)$, and let $Y_\bullet\colon\Delta^{\op}\to\Fun(\mathcal R,\Spa)_{/W}$ be a simplicial object augmented over~$W$.
Assume that for every $R\in\mathcal R$ and every $b\in W(R)$, there is a nonempty space $F_b$ such that the fibre of $Y_L(R)\to W(R)$ over $b$ is equivalent, naturally in $[L]\in\Delta^{\op}$, to $F_b^{L+1}$, with simplicial operators acting by selection and repetition of coordinates.
Then $\abs{[L]\mapsto Y_L}\xrightarrow{\simeq}W$ in $\Fun(\mathcal R,\Spa)$.
\end{lemma}
\begin{proof}[prf:unival-cech-weight-realization]
Colimits in $\Fun(\mathcal R,\Spa)$ are computed pointwise.
For every $R\in\mathcal R$, the canonical map from $Y_\bullet(R)$ to the \v{C}ech nerve of $Y_0(R)\to W(R)$ is an equivalence, because in degree $L$ its fibre over each $b\in W(R)$ is the equivalence $F_b^{L+1}\to F_b^{L+1}$ induced by the $L+1$ vertex maps.
Since every $F_b$ is nonempty, $Y_0(R)\to W(R)$ is surjective on components and hence a quotient morphism in $\Spa$ (\cite[{Proposition~10.2.4.17, \href{https://kerodon.net/tag/04YD}{Tag\nobreakspace 04YD}}]{Lur18}).
Thus $\abs{Y_\bullet(R)}\xrightarrow{\simeq}W(R)$ (\cite[{Proposition~10.2.2.4, \href{https://kerodon.net/tag/04WL}{Tag\nobreakspace 04WL}}]{Lur18}).
\end{proof}

\needspace{6\baselineskip}
\begin{construction}[Partial-descent flags]
\label{con:unival-partial-flag}
Let $n\geq1$, let $X\in\Mol_n$, and let $0\leq k\leq n-1$.
Let $(r\colon A\actto X,S)$ be a $k$-finite localization presentation of $X$ (\lk{definition.10.6.3}{Definition\nobreakspace 10.6.3\null }), and write $P:=P_{A,S}$ and $u:=u_{r,S}$.
For $k=0$, put $P_{-1}:=\varnothing$ and $S_0:=\varnothing$.
Let $\mathcal U\subseteq\pi_0\Gen_k(A)$ be a finite set of contractible components, put
\[
  \Gen_k^{\setminus\mathcal U}(A):=\Gen_k(A)\setminus\bigcup_{\Gamma\in\mathcal U}\Gamma,
  \qquad
  S_k^{\setminus\mathcal U}:=S_k\setminus\mathcal U,
\]
and let $\tilde\partial_k\colon\Gen_k(A)\to\Map(\partial c_k,P_{k-1})$ be the composite of $\partial_k$ (\lk{definition.2.1.2}{Definition\nobreakspace 2.1.2\null }) with $A_{\leq k-1}\to P_{k-1}$.
Define
\[
  P_k^{(\mathcal U)}:=\Bigl(P_{k-1}\bigl[\tilde\partial_k|_{\Gen_k^{\setminus\mathcal U}(A)}\bigr]\Bigr)\bigl[(S_k^{\setminus\mathcal U})^{-1}\bigr]\in\Catn{k},
\]
with canonical functor $i_{\mathcal U}\colon P_k^{(\mathcal U)}\to P_k$ under $P_{k-1}$ and augmentation $u_k\circ i_{\mathcal U}\colon P_k^{(\mathcal U)}\to X_{\leq k}$, and let $P^{(\mathcal U)}$ be the $k$-flag
\[
  P^{(\mathcal U)}:=\bigl(P_0\longrightarrow\cdots\longrightarrow P_{k-1}\longrightarrow P_k^{(\mathcal U)}\bigr)
\]
over $(X_{\leq k})_{\leq\bullet}$.
\end{construction}

\begin{construction}[Single-generator \v{C}ech resolutions]
\label{con:unival-single-generator-cech}
In the setting of \lk{construction.10.6.6}{Construction\nobreakspace 10.6.6\null }, fix $\Gamma\in\mathcal U$ and $L\geq0$, and choose a point $e\in\Gamma$.
Let $\gamma_\Gamma\colon c_k\to P_k$ be the image of the generator $\gamma(e)\colon c_k\to A_{\leq k}$, and write $\tilde\partial_k(\Gamma)\colon\partial c_k\to P_{k-1}$ for the value of $\tilde\partial_k$ at~$e$.
If $\Gamma\in S_k$, then $\gamma_\Gamma$ is invertible in $P_k$ (\lk{lemma.10.2.8}{Lemma\nobreakspace 10.2.8\null }), and $\gamma_\Gamma^{-1}$ denotes its inverse, whose boundary $\tilde\partial_k(\Gamma)^{\mathrm{rev}}$ is $\tilde\partial_k(\Gamma)$ with the two $(k-1)$-dimensional hemispheres exchanged.
Define $\check{C}_L^{(k,\Gamma)}$ in $(\Catn{k})_{P_k^{(\mathcal U)}//X_{\leq k}}$ by freely attaching the following $k$-cells to $P_k^{(\mathcal U)}$:
\begin{enumerate}[label=\textup{(\alph*)}]
  \item forward cells $f_0,\dots,f_L$ along $\tilde\partial_k(\Gamma)$, sent to $u_k(\gamma_\Gamma)$;
  \item if $\Gamma\in S_k$, also backward cells $g_0,\dots,g_L$ along $\tilde\partial_k(\Gamma)^{\mathrm{rev}}$, sent to $u_k(\gamma_\Gamma^{-1})$.
\end{enumerate}
Let $K_L^{(k,\Gamma)}$ be the $k$-flag
\[
  K_L^{(k,\Gamma)}:=\bigl(P_0\longrightarrow\cdots\longrightarrow P_{k-1}\longrightarrow\check{C}_L^{(k,\Gamma)}\bigr)
\]
with the resulting augmentation $u_K\colon K_L^{(k,\Gamma)}\to(X_{\leq k})_{\leq\bullet}$.
\end{construction}

\needspace{7\baselineskip}
\begin{lemma}[Connectivity and \v{C}ech resolution of partial-descent flags]
\label{lem:unival-partial-flag-well-defined}
In the setting of \lk{construction.10.6.6}{Construction\nobreakspace 10.6.6\null } and \lk{construction.10.6.7}{Construction\nobreakspace 10.6.7\null }, with weights as in \lk{definition.10.6.1}{Definition\nobreakspace 10.6.1\null }:
\begin{enumerate}[label=\textup{(\roman*)}]
  \item\ilb{item:unival-partial-flag-connectivity} $P^{(\mathcal U)}$ and $K_L^{(k,\Gamma)}$ are flagged $(\infty,k)$-categories for every $\Gamma\in\mathcal U$ and $L\geq0$.
  \item\ilb{item:unival-partial-flag-endpoints} $P^{(\varnothing)}\simeq P_{\leq k}$.
  If $\Gen_k(A)$ is finite discrete and $\mathcal U=\pi_0\Gen_k(A)$, then $w_{P^{(\mathcal U)}}\simeq w_{P_{\leq k-1}}$.
  For every $\Gamma\in\mathcal U\setminus S_k$, $K_0^{(k,\Gamma)}\simeq P^{(\mathcal U\setminus\{\Gamma\})}$ over $(X_{\leq k})_{\leq\bullet}$.
  \item\ilb{item:unival-partial-flag-cech-descent} For every $\Gamma\in\mathcal U$, the assignment $[L]\mapsto K_L^{(k,\Gamma)}$ is a cosimplicial object of $(\fCatn{k})_{/(X_{\leq k})_{\leq\bullet}}$, and
  \[
    \abs[\big]{[L]\longmapsto w_{K_L^{(k,\Gamma)}}}\xrightarrow{\;\simeq\;}w_{P^{(\mathcal U)}}
    \qquad\text{in }\Fun\bigl(\Res_{\Luniv}(X),\Spa\bigr).
  \]
\end{enumerate}
\end{lemma}
\begin{proof}[prf:unival-partial-flag-well-defined]
\emph{Assertion~\lk{section*.1221}{\textup{{\textup  {(i)}}\null }}.}
For $k=0$, a flag is a space and there is nothing to prove.
Let $k\geq1$ and $0\leq i\leq k-1$.
The functors $P_{k-1}\to P_k^{(\mathcal U)}\to\check{C}_L^{(k,\Gamma)}$ are composites of cobase changes of small colimits (space copowers) of $\partial c_k\to c_k$ and $\walkingid\colon c_k\to c_{k-1}$, so they are $(k-1)$-connective (\lk{notation.1.1.8}{Notation\nobreakspace 1.1.8\null }, \lk{lemma.10.2.6}{Lemma\nobreakspace 10.2.6\null }, \lk{section*.505}{Corollary\nobreakspace 5.3.21\null \nobreakspace\textup{{\textup  {(ii)}}\null }}).
Since $P_i\to P_{k-1}$ is $i$-connective, so are $P_i\to P_k^{(\mathcal U)}$ and $P_i\to\check{C}_L^{(k,\Gamma)}$ (\lk{definition.2.4.3}{Definition\nobreakspace 2.4.3\null }).

\emph{Assertion~\lk{section*.1222}{\textup{{\textup  {(ii)}}\null }}.}
For $\mathcal U=\varnothing$, \lk{lemma.10.2.4}{Lemma\nobreakspace 10.2.4\null } and \lk{lemma.10.2.8}{Lemma\nobreakspace 10.2.8\null } give
\[
  P_k^{(\varnothing)}\;=\;\bigl(P_{k-1}[\tilde\partial_k]\bigr)\bigl[S_k^{-1}\bigr]
  \;\simeq\;A_{\leq k}\bigl[S_{\leq k}^{-1}\bigr]\;\simeq\;P_k.
\]
If $\Gen_k(A)$ is finite discrete and $\mathcal U=\pi_0\Gen_k(A)$, then $P_k^{(\mathcal U)}=P_{k-1}$.
For $k=0$, this category is empty and $w_{P^{(\mathcal U)}}=\const_\ast$.
For $k\geq1$, a map of flags out of $P^{(\mathcal U)}$ is determined by its restriction to $P_{\leq k-1}$, so $w_{P^{(\mathcal U)}}\simeq w_{P_{\leq k-1}}$.
Finally, let $\Gamma\in\mathcal U\setminus S_k$.
Then $\check{C}_0^{(k,\Gamma)}$ attaches a single forward cell along $\tilde\partial_k(\Gamma)$ after localizing at $S_k^{\setminus\mathcal U}=S_k^{\setminus(\mathcal U\setminus\{\Gamma\})}$.
Cell attachment commutes with localization at cells of the base (\lk{lemma.10.2.4}{Lemma\nobreakspace 10.2.4\null }), so this is $P_k^{(\mathcal U\setminus\{\Gamma\})}$ over $X_{\leq k}$.

\emph{Assertion~\lk{section*.1223}{\textup{{\textup  {(iii)}}\null }}.}
The category $\check{C}_L^{(k,\Gamma)}$ is the $(L+1)$-fold copower of $\check{C}_0^{(k,\Gamma)}$ in $(\Catn{k})_{P_k^{(\mathcal U)}//X_{\leq k}}$, which defines the cosimplicial structure.
Let $(R,\nu)\in\Res_{\Luniv}(X)$ and $\alpha\in w_{P^{(\mathcal U)}}(R,\nu)$.
Let $F_\Gamma^+(\alpha)$ be the space of $k$-cells of $R_k$ over $u_k(\gamma_\Gamma)$ with boundary $\alpha\circ\tilde\partial_k(\Gamma)$, and, if $\Gamma\in S_k$, let $F_\Gamma^-(\alpha)$ be the space of $k$-cells of $R_k$ over $u_k(\gamma_\Gamma^{-1})$ with boundary $\alpha\circ\tilde\partial_k(\Gamma)^{\mathrm{rev}}$.
Then the fibre of $w_{K_L^{(k,\Gamma)}}(R,\nu)\to w_{P^{(\mathcal U)}}(R,\nu)$ over $\alpha$ is, naturally in $[L]\in\Delta^{\op}$, the space $F_\Gamma^+(\alpha)^{L+1}$ if $\Gamma\notin S_k$ and $(F_\Gamma^+(\alpha)\times F_\Gamma^-(\alpha))^{L+1}$ if $\Gamma\in S_k$.
The functor $R_k\to R_n\simeq X$ is $k$-connective, and hence so is $\nu_k\colon R_k\to X_{\leq k}$ (\lk{section*.514}{Lemma\nobreakspace 5.3.25\null \nobreakspace\textup{{\textup  {(ii)}}\null }}).
Therefore $F_\Gamma^+(\alpha)$ and, if $\Gamma\in S_k$, $F_\Gamma^-(\alpha)$ are nonempty (\lk{definition.2.4.2}{Definition\nobreakspace 2.4.2\null }), and \lk{lemma.10.6.5}{Lemma\nobreakspace 10.6.5\null } applies.
\end{proof}

We now realize the flags $K_L^{(k,\Gamma)}$, up to retracts, by localization presentations.

\begin{construction}[Substituted localization presentations]
\label{con:unival-generator-substitution}
In the setting of \lk{construction.10.6.6}{Construction\nobreakspace 10.6.6\null }, fix $\Gamma\in\mathcal U$, and put $\mathcal U':=\mathcal U\setminus\{\Gamma\}$ and $d':=n-k\geq1$.
Let $p:=1$ if $\Gamma\in S_k$ and $p:=0$ otherwise, put $t:=k-p$, and fix $L\geq0$, with $L\geq1$ if $p=0$.

Let $\xi=(S_{\mathrm{ctx}}\xleftarrow{u_{\mathrm{ctx}}}A_B\xrightarrow{}Q)\in\SubSpan_n$ be the substitution span of the occurrence of $(\walkingid^{d'})^*\gamma(e)$ at the point $e\in\Gamma$ of \lk{construction.10.6.7}{Construction\nobreakspace 10.6.7\null }, as in \lk{lemma.10.5.5}{Lemma\nobreakspace 10.5.5\null }.
Thus $Q=(\walkingid^{d'})^*C_\Gamma$, where $C_\Gamma=\At(B_\Gamma)$ has profile $b\colon\partial c_k\actto B_\Gamma$.
Write $B:=B_\xi$ and $D:=D_\xi$ (\lk{notation.10.5.3}{Notation\nobreakspace 10.5.3\null }), so that $A\simeq D\amalg_B Q$, and put $D_\Gamma:=\Gen_k(D)\times_{\Gen_k(A)}\Gamma$.
Let $Q'=F_b(D_0)$, $S_{\mathrm{new}}$, and $\Gen_k^{\mathrm{ext}}(Q')$ be as in \lk{construction.10.5.1}{Construction\nobreakspace 10.5.1\null } for $C_\Gamma$, $p$, and $L$, with the boundary equivalence $\beta'\colon\partial Q'\xrightarrow{\simeq}\partial Q$ of \lk{section*.1209}{Lemma\nobreakspace 10.5.2\null \nobreakspace\textup{{\textup  {(i)}}\null }}.
By $\beta'$ and $\At\dashv\partial$ (\lk{theorem.3.3.3}{Theorem\nobreakspace 3.3.3\null }), the molecule $Q'$ defines a substitution span $\xi'=(S_{\mathrm{ctx}}\xleftarrow{u_{\mathrm{ctx}}}A_B\xrightarrow{}Q')$, and we put
\[
  A':=\subst(\xi')\;\simeq\;D\mathop{\amalg}_BQ'\;\in\Mol_n.
\]
Let $S_D:=S\setminus\{\Gamma\}$, regarded as a subset of $\pi_0\Gen_{>0}(D)\setminus\pi_0D_\Gamma$ (\lk{section*.1214}{Lemma\nobreakspace 10.5.5\null \nobreakspace\textup{{\textup  {(i)}}\null }}), and let $S':=S_D\cup S_{\mathrm{new}}\subseteq\pi_0\Gen_{>0}(A')$.
Finally, let $S_B\subseteq\pi_0\Gen_{>0}(B_\Gamma)$ be the preimage of $S$, where $\Gen_j(B_\Gamma)=\Gen_j(B)$ for $j<k$ (\lk{lemma.10.4.7}{Lemma\nobreakspace 10.4.7\null }).
\end{construction}

\needspace{8\baselineskip}
\begin{lemma}[Substituting the replacement molecule at a generator]
\label{lem:unival-double-cone-substitution}
In the setting of \lk{construction.10.6.9}{Construction\nobreakspace 10.6.9\null }:
\begin{enumerate}[label=\textup{(\roman*)}]
  \item\ilb{item:unival-double-cone-substitution-generators} For every $j>k$, $\Gen_j(A')$ is finite discrete.
  In degree $k$,
  \[
    \Gen_k(A')\;\simeq\;\bigl(\Gen_k(A)\setminus\Gamma\bigr)\amalg\Gamma^{\mathrm{out}}\amalg G_{\mathrm{int}},
  \]
  where $\Gamma^{\mathrm{out}}:=D_\Gamma\amalg_{\Gen_k(B)}\Gen_k^{\mathrm{ext}}(Q')\simeq\mathbb S^{d'-1}$ is disjoint from $S'$, and $G_{\mathrm{int}}$ is as in \lk{section*.1206}{Lemma\nobreakspace 10.4.14\null \nobreakspace\textup{{\textup  {(ii)}}\null }}.
  In particular, every element of $\mathcal U'$ is a contractible component of $\Gen_k(A')$, and it lies in $S'$ if and only if it lies in~$S$.
  \item\ilb{item:unival-double-cone-substitution-presentation} There is an equivalence
  \[
    \Phi\colon A'\bigl[(S')^{-1}\bigr]\xrightarrow{\;\simeq\;}A\bigl[S^{-1}\bigr]
  \]
  whose restriction to $D$ is the canonical functor $D\to A\to A[S^{-1}]$, and whose restriction to $Q'$ is
  \[
    Q'\longrightarrow Q'\bigl[(S_B\cup S_{\mathrm{new}})^{-1}\bigr]\xrightarrow[\;\simeq\;]{\;\phi_0\;}Q\bigl[S_Q^{-1}\bigr]\longrightarrow A\bigl[S^{-1}\bigr]
  \]
  with $\phi_0$ as in \lk{section*.1211}{Lemma\nobreakspace 10.5.2\null \nobreakspace\textup{{\textup  {(iii)}}\null }}.
  The composite $r'\colon A'\to A'[(S')^{-1}]\xrightarrow{\Phi}A[S^{-1}]\simeq X$ is active, and $(r',S')$ is a $k$-finite localization presentation of $X$ with $(u_{r',S'})_n\simeq u_n\circ\Phi$.
\end{enumerate}
\end{lemma}
\begin{proof}[prf:unival-double-cone-substitution]
By \lk{lemma.10.5.5}{Lemma\nobreakspace 10.5.5\null }, $\Gen_j(D)\xrightarrow{\simeq}\Gen_j(A)$ for every $j\neq k$, $\Gen_k(D)\setminus D_\Gamma\xrightarrow{\simeq}\Gen_k(A)\setminus\Gamma$, and $\Gen_k(B)\simeq\mathbb S^{d'-1}\xrightarrow{\simeq}D_\Gamma$.
By \lk{lemma.10.4.7}{Lemma\nobreakspace 10.4.7\null } at $r=d'$, $B\simeq\partial_{\mathrm{cat}}Q$ is $B_\Gamma$ with the generators $\Gen_k(B)$ attached, and $B\to Q\simeq C_\Gamma$ sends each of these generators to the top cell of $C_\Gamma$.

\emph{Assertion~\lk{section*.1225}{\textup{{\textup  {(i)}}\null }}.}
The generator spaces of $A'\simeq D\amalg_B Q'$ form a pushout (\lk{proposition.7.1.8}{Proposition\nobreakspace 7.1.8\null }, \lk{lemma.2.1.7}{Lemma\nobreakspace 2.1.7\null }).
By \lk{section*.1210}{Lemma\nobreakspace 10.5.2\null \nobreakspace\textup{{\textup  {(ii)}}\null }}, both maps from $\Gen_k(B)\simeq\mathbb S^{d'-1}$ to $D_\Gamma$ and to $\Gen_k^{\mathrm{ext}}(Q')$ are equivalences.
This gives the decomposition of $\Gen_k(A')$, and $\Gen_j(A')$ is finite discrete for $j>k$ because $\Gen_j(A)$ and $\Gen_j(Q')$ are.
The set $S_D$ is disjoint from $\pi_0D_\Gamma$, and $S_{\mathrm{new}}$ is disjoint from $\pi_0\Gen_k^{\mathrm{ext}}(Q')$, so $\Gamma^{\mathrm{out}}$ is disjoint from $S'$.
The components in $\mathcal U'$ lie in $\Gen_k(D)\setminus D_\Gamma$, which is a summand of $\Gen_k(A')$ and meets $S'$ in $S_D$.

\emph{Assertion~\lk{section*.1226}{\textup{{\textup  {(ii)}}\null }}.}
Define families of cells as follows.
\begin{enumerate}[label=\textup{(\alph*)}]
  \item If $p=0$, put $S_D^+:=S_D$, $S_B^+:=S_B$, $S_Q:=S_B$, and $S_{Q'}:=S_B\cup S_{\mathrm{new}}$.
  \item If $p=1$, put $S_D^+:=S_D\cup\pi_0D_\Gamma$, $S_B^+:=S_B\cup\pi_0\Gen_k(B)$, $S_Q:=S_B\cup\{\Gamma\}$, and $S_{Q'}:=S_B\cup S_{\mathrm{new}}\cup\pi_0\Gen_k^{\mathrm{ext}}(Q')$.
\end{enumerate}
Every cell of $S_B^+$ maps into the path component of a cell of $S_D^+$, of $S_Q$, and of $S_{Q'}$.
By \lk{section*.1211}{Lemma\nobreakspace 10.5.2\null \nobreakspace\textup{{\textup  {(iii)}}\null }}, $\phi_0$ is an equivalence under $B_\Gamma$ that identifies the localized marks and is compatible with the two boundary functors from $B\simeq\partial_{\mathrm{cat}}Q\simeq\partial_{\mathrm{cat}}Q'$.

For $p=0$, put $\phi:=\phi_0$, which is an equivalence under $B[(S_B^+)^{-1}]$ (\lk{section*.1173}{Lemma\nobreakspace 10.2.3\null \nobreakspace\textup{{\textup  {(i)}}\null }}).
For $p=1$, every generator in $\Gen_k(B)$ maps to the top cell of $C_\Gamma$, which is invertible in $Q[S_Q^{-1}]$.
Since $\phi_0$ is an equivalence under $B$, the image $\Gen_k^{\mathrm{ext}}(Q')$ of $\Gen_k(B)$ is invertible in $Q'[(S_B\cup S_{\mathrm{new}})^{-1}]$.
Hence $Q'[(S_B\cup S_{\mathrm{new}})^{-1}]\xrightarrow{\simeq}Q'[S_{Q'}^{-1}]$ by \lk{lemma.10.2.3}{Lemma\nobreakspace 10.2.3\null }, and $\phi_0$ induces an equivalence $\phi\colon Q'[S_{Q'}^{-1}]\xrightarrow{\simeq}Q[S_Q^{-1}]$ under $B[(S_B^+)^{-1}]$.
For the same reason, \lk{corollary.10.5.7}{Corollary\nobreakspace 10.5.7\null } applies to $S'$ and gives $A'[(S')^{-1}]\xrightarrow{\simeq}A'[(S'\cup\pi_0D_\Gamma)^{-1}]$.

In both cases, $S_D^+$ and $S_Q$ together give the family $S$ on $A$, and $S_D^+$ and $S_{Q'}$ together give $S'$ on $A'$ if $p=0$ and $S'\cup\pi_0D_\Gamma$ if $p=1$.
Applying \lk{lemma.10.5.6}{Lemma\nobreakspace 10.5.6\null } to $\phi$ gives $\Phi$ with the stated restrictions, and shows that $r'$ is active.
Every component in $S'$ is contractible.
Thus $(r',S')$ is a $k$-finite localization presentation of $X$, and $(u_{r',S'})_n\simeq u_n\circ\Phi$ by construction (\lk{section*.1183}{Definition\nobreakspace 10.3.1\null \nobreakspace\textup{{\textup  {(1)}}\null }}).
\end{proof}

\needspace{8\baselineskip}
\begin{lemma}[Partial flags after substituting the replacement molecule]
\label{lem:unival-substitution-partial-flag}
In the setting of \lk{construction.10.6.9}{Construction\nobreakspace 10.6.9\null }, let $P':=P_{A',S'}$ be the flag of the localization presentation of \lk{lemma.10.6.10}{Lemma\nobreakspace 10.6.10\null }, and put $G:=B_\Gamma[S_B^{-1}]\amalg_{\partial c_k}\Sigma^t(-)$ (\lk{lemma.10.4.6}{Lemma\nobreakspace 10.4.6\null }).
Define $\Lambda_{\mathrm{sub}}$ and $\Lambda_{\mathrm{Cech}}$ in $(\Catn{p})_{\partial c_p/}$ as follows.
\begin{enumerate}[label=\textup{(\alph*)}]
  \item If $p=0$, put $\Lambda_{\mathrm{sub}}:=(D_0)_{\leq0}$ and $\Lambda_{\mathrm{Cech}}:=\{0,\dots,L\}$.
  \item If $p=1$, put $\Lambda_{\mathrm{sub}}:=(D_0)_{\leq1}[\{e^-,e^+\}^{-1}]$, and let $\Lambda_{\mathrm{Cech}}$ be the free $1$-category on the objects $0,3$ and the arrows $f_0,\dots,f_L\colon0\to3$ and $g_0,\dots,g_L\colon3\to0$, both under $\partial c_1=\{0,3\}$.
\end{enumerate}
Then there are equivalences in $\Catn{k}$,
\[
  (P')_k^{(\mathcal U')}\;\simeq\;P_k^{(\mathcal U)}\mathop{\amalg}_{B_\Gamma[S_B^{-1}]}G(\Lambda_{\mathrm{sub}})\;\simeq\;P_k^{(\mathcal U)}\mathop{\amalg}_{\partial c_k}\Sigma^t(\Lambda_{\mathrm{sub}}),
  \qquad
  \check{C}_L^{(k,\Gamma)}\;\simeq\;P_k^{(\mathcal U)}\mathop{\amalg}_{\partial c_k}\Sigma^t(\Lambda_{\mathrm{Cech}}),
\]
where the pushouts over $\partial c_k$ are formed along $\tilde\partial_k(\Gamma)\colon\partial c_k\to P_k^{(\mathcal U)}$.
Under the first equivalence, $P_k^{(\mathcal U)}$ is the localization at $S_D$ of $D_{\leq k}$ with the generators in $\mathcal U'\cup\pi_0D_\Gamma$ removed, and $G(\Lambda_{\mathrm{sub}})$ is the localization of $Q'_{\leq k}$ at $S_B$ if $p=0$ and at $S_B\cup\{e^-,e^+\}$ if $p=1$.
\end{lemma}
\begin{proof}[prf:unival-substitution-partial-flag]
For a free category $Z$ and a set $\mathcal V$ of path components of $\Gen_k(Z)$, write $Z^{\setminus\mathcal V}_{\leq k}$ for the free $k$-category on the generators of $Z$ of dimension at most $k$ that do not lie in $\mathcal V$.
By \lk{lemma.10.2.8}{Lemma\nobreakspace 10.2.8\null }, \lk{lemma.10.2.4}{Lemma\nobreakspace 10.2.4\null }, and \lk{section*.1174}{Lemma\nobreakspace 10.2.3\null \nobreakspace\textup{{\textup  {(ii)}}\null }}, \lk{construction.10.6.6}{Construction\nobreakspace 10.6.6\null } gives
\[
  P_k^{(\mathcal U)}\;\simeq\;A^{\setminus\mathcal U}_{\leq k}\bigl[(S_{\leq k}\setminus\mathcal U)^{-1}\bigr],
  \qquad
  (P')_k^{(\mathcal U')}\;\simeq\;(A')^{\setminus\mathcal U'}_{\leq k}\bigl[(S'_{\leq k}\setminus\mathcal U')^{-1}\bigr].
\]

\emph{Step~1: decomposition along $A'\simeq D\amalg_BQ'$.}
Write $S_{D,\leq k}^{\setminus\mathcal U'}$ for the elements of $S_D$ of degree at most $k$ outside $\mathcal U'$, and put $S_{Q',\leq k}:=S_B$ if $p=0$ and $S_{Q',\leq k}:=S_B\cup\{e^-,e^+\}$ if $p=1$.
Truncation of computads and $\Free$ preserve colimits (\lk{lemma.2.1.7}{Lemma\nobreakspace 2.1.7\null }), and the components in $\mathcal U'$ are disjoint from $\Gen_k(B)$, so $(A')^{\setminus\mathcal U'}_{\leq k}\simeq D^{\setminus\mathcal U'}_{\leq k}\amalg_B Q'_{\leq k}$.
The elements of $S_{\mathrm{new}}$ of degree at most $k$ are $e^\pm$ if $p=1$, and there are none if $p=0$.
Hence \lk{lemma.10.2.4}{Lemma\nobreakspace 10.2.4\null } gives
\[
  (P')_k^{(\mathcal U')}
  \;\simeq\;
  D^{\setminus\mathcal U'}_{\leq k}\bigl[(S_{D,\leq k}^{\setminus\mathcal U'})^{-1}\bigr]
  \mathop{\amalg}_{B[S_B^{-1}]}
  Q'_{\leq k}\bigl[S_{Q',\leq k}^{-1}\bigr].
\]

\emph{Step~2: cancelling $B[S_B^{-1}]$.}
Put $D^\circ:=D^{\setminus(\mathcal U'\cup\pi_0D_\Gamma)}_{\leq k}$.
By \lk{lemma.10.5.5}{Lemma\nobreakspace 10.5.5\null }, $D\to A$ induces an equivalence $D^\circ\xrightarrow{\simeq}A^{\setminus\mathcal U}_{\leq k}$ that matches $S_{D,\leq k}^{\setminus\mathcal U'}$ with $S_{\leq k}\setminus\mathcal U$.
The generators in $D_\Gamma\simeq\Gen_k(B)$ are attached along $B$, and $B$ is $B_\Gamma$ with $\Gen_k(B)$ attached, so $D^{\setminus\mathcal U'}_{\leq k}\simeq D^\circ\amalg_{B_\Gamma}B$.
By \lk{lemma.10.2.4}{Lemma\nobreakspace 10.2.4\null },
\[
  D^{\setminus\mathcal U'}_{\leq k}\bigl[(S_{D,\leq k}^{\setminus\mathcal U'})^{-1}\bigr]
  \;\simeq\;
  P_k^{(\mathcal U)}\mathop{\amalg}_{B_\Gamma[S_B^{-1}]}B\bigl[S_B^{-1}\bigr],
\]
and pasting pushouts gives $(P')_k^{(\mathcal U')}\simeq P_k^{(\mathcal U)}\amalg_{B_\Gamma[S_B^{-1}]}Q'_{\leq k}[S_{Q',\leq k}^{-1}]$.

\emph{Step~3: the localization of $Q'_{\leq k}$ is $G(\Lambda_{\mathrm{sub}})$.}
The pole hypothesis of \lk{section*.1190}{Lemma\nobreakspace 10.4.6\null \nobreakspace\textup{{\textup  {(iii)}}\null }} is vacuous for $p=0$.
For $p=1$ it holds for $D_0$ by \lk{section*.1205}{Lemma\nobreakspace 10.4.14\null \nobreakspace\textup{{\textup  {(i)}}\null }}, and for $(D_0)_{\leq1}$ because truncation to dimension $1$ does not change $\Gen_0$.
Hence $F_b((D_0)_{\leq p})$ and $F_b(D_0)_{\leq k}=Q'_{\leq k}$ are free on the same computad (\lk{corollary.2.4.1}{Corollary\nobreakspace 2.4.1\null }).
By \lk{section*.1189}{Lemma\nobreakspace 10.4.6\null \nobreakspace\textup{{\textup  {(ii)}}\null }} and \lk{lemma.10.2.4}{Lemma\nobreakspace 10.2.4\null }, $Q'_{\leq k}[S_{Q',\leq k}^{-1}]\simeq G(\Lambda_{\mathrm{sub}})$.
Cancelling $B_\Gamma[S_B^{-1}]$ gives the second description of $(P')_k^{(\mathcal U')}$, because $\partial c_k\to B_\Gamma\to P_k^{(\mathcal U)}$ is $\tilde\partial_k(\Gamma)$: the atom $C_\Gamma=\At(B_\Gamma)$ is the support of $\gamma(e)$ (\lk{proposition.3.3.4}{Proposition\nobreakspace 3.3.4\null }).

\emph{Step~4: the \v{C}ech category.}
The category $\Lambda_{\mathrm{Cech}}$ is obtained from $\partial c_p$ by attaching the $p$-cells $f_i$ and, for $p=1$, $g_i$, where the cells $0,\dots,L$ of $\Lambda_{\mathrm{Cech}}$ play the role of the $f_i$ for $p=0$.
By \lk{section*.1188}{Lemma\nobreakspace 10.4.6\null \nobreakspace\textup{{\textup  {(i)}}\null }} over $P_k^{(\mathcal U)}$ with $X=\partial c_p$, $P_k^{(\mathcal U)}\amalg_{\partial c_k}\Sigma^t(\Lambda_{\mathrm{Cech}})$ is the category $\check{C}_L^{(k,\Gamma)}$ of \lk{construction.10.6.7}{Construction\nobreakspace 10.6.7\null }.
\end{proof}

\needspace{7\baselineskip}
\begin{lemma}[The \v{C}ech flag is a retract of the substituted partial flag]
\label{lem:unival-cech-retraction}
In the setting of \lk{construction.10.6.9}{Construction\nobreakspace 10.6.9\null } and \lk{lemma.10.6.11}{Lemma\nobreakspace 10.6.11\null }, the augmented $k$-flag $K_L^{(k,\Gamma)}$ of \lk{construction.10.6.7}{Construction\nobreakspace 10.6.7\null } is a retract of $(P')^{(\mathcal U')}$ in $(\fCatn{k})_{/(X_{\leq k})_{\leq\bullet}}$.
\end{lemma}
\begin{proof}[prf:unival-cech-retraction]
\emph{Step~1: a retraction $\bar\pi\colon\Lambda_{\mathrm{sub}}\rightleftarrows\Lambda_{\mathrm{Cech}}\colon\bar\sigma$ in $(\Catn{p})_{\partial c_p/}$.}
We use the generators of $D_0$ computed in \lk{section*.1206}{Lemma\nobreakspace 10.4.14\null \nobreakspace\textup{{\textup  {(ii)}}\null }}.
\begin{enumerate}[label=\textup{(\alph*)}]
  \item If $p=0$, then $\Lambda_{\mathrm{sub}}\simeq\Gen_0^{\mathrm{ext}}(D_0)\amalg\{O_1,\dots,O_L\}$ with $\Gen_0^{\mathrm{ext}}(D_0)\simeq\mathbb S^{d'-1}$.
  Let $\bar\pi$ send $\Gen_0^{\mathrm{ext}}(D_0)$ to $0$ and $O_i$ to $i$, and let $\bar\sigma$ send $0$ to a point of the nonempty space $\Gen_0^{\mathrm{ext}}(D_0)$ and $i$ to $O_i$ for $1\leq i\leq L$.
  \item If $p=1$, then $(D_0)_{\leq1}$ is free on the objects $0,1,2,3$, the arrows $a_i\colon0\to1$, $b_i\colon1\to2$, $z\colon2\to3$, $e^-\colon0\to2$, and $e^+\colon1\to3$, and the arrows $0\to3$ in $\Gen_1^{\mathrm{ext}}(D_0)$.
  Define $\bar\pi$ and $\bar\sigma$ on generators, for $0\leq i\leq L$, by
  \begin{equations*}[rL]
    \bar\pi &\colon 0,2\mapsto0,\;\;1,3\mapsto3,\;\;e^-\mapsto\id_0,\;\;e^+\mapsto\id_3,\;\;z,\Gen_1^{\mathrm{ext}}(D_0)\mapsto f_0,\;\;a_i\mapsto f_i,\;\;b_i\mapsto g_i,\\
    \bar\sigma &\colon 0\mapsto0,\;\;3\mapsto3,\;\;f_i\mapsto e^+\circ a_i,\;\;g_i\mapsto(e^-)^{-1}\circ b_i\circ(e^+)^{-1}.
  \end{equations*}
  The functor $\bar\pi$ is defined on $\Lambda_{\mathrm{sub}}$ because it sends $e^\pm$ to identities (\lk{section*.1173}{Lemma\nobreakspace 10.2.3\null \nobreakspace\textup{{\textup  {(i)}}\null }}).
\end{enumerate}
In both cases, $\bar\pi\circ\bar\sigma\simeq\id_{\Lambda_{\mathrm{Cech}}}$ on generators, and hence under $\partial c_p$ because $\Lambda_{\mathrm{Cech}}$ is free.

\emph{Step~2: a retraction $\pi\colon(P')^{(\mathcal U')}\rightleftarrows K_L^{(k,\Gamma)}\colon\sigma$ in $\fCatn{k}$.}
At level $k$, let $\pi_k$ and $\sigma_k$ be the functors obtained by applying $P_k^{(\mathcal U)}\amalg_{\partial c_k}\Sigma^t(-)$ to $\bar\pi$ and $\bar\sigma$ (\lk{lemma.10.6.11}{Lemma\nobreakspace 10.6.11\null }).
The levels below $k$ are $P_j=A_{\leq j}[S_{\leq j}^{-1}]$ and $P'_j=A'_{\leq j}[(S'_{\leq j})^{-1}]$ (\lk{lemma.10.2.8}{Lemma\nobreakspace 10.2.8\null }), and $S'$ and $S$ agree in degrees below~$k$.
By \lk{section*.1210}{Lemma\nobreakspace 10.5.2\null \nobreakspace\textup{{\textup  {(ii)}}\null }}, $B_\Gamma\to Q'$ is an equivalence on generators of degree less than $t$.
Hence $P'_j\simeq P_j$ for $j<t$, and we let $\pi_j$ be this equivalence and $\sigma_j$ its inverse.
For $p=0$, this covers all $j<k$.
For $p=1$, the category $P'_{k-1}$ is $P_{k-1}$ with the two cells $U_\Gamma=\iota_{D_0}\Sigma^{k-1}(2)$ and $V_\Gamma=\iota_{D_0}\Sigma^{k-1}(1)$ attached along the common boundary of the two hemispheres $p_\Gamma^\pm\colon c_{k-1}\to P_{k-1}$ of $\tilde\partial_k(\Gamma)$.
Let $\pi_{k-1}$ be the identity on $P_{k-1}$ and send $U_\Gamma\mapsto p_\Gamma^-$ and $V_\Gamma\mapsto p_\Gamma^+$, and let $\sigma_{k-1}$ be the inclusion $P_{k-1}\to P'_{k-1}$.
Because $\Sigma^{k-1}$ carries the objects $0,3$ to $p_\Gamma^-,p_\Gamma^+$, these functors are compatible with $\pi_k$ and $\sigma_k$.
They form maps of flags $\pi$ and $\sigma$ with $\pi\circ\sigma\simeq\id_{K_L^{(k,\Gamma)}}$.

\emph{Step~3: reduction to a homotopy at level $n$.}
Let $u'$ be the augmentation of $P'$, and let $i'\colon(P')_k^{(\mathcal U')}\to P'_k$ be the canonical functor of \lk{construction.10.6.6}{Construction\nobreakspace 10.6.6\null }.
Maps of $k$-flags into $(X_{\leq k})_{\leq\bullet}$ are determined at level~$k$ (\lk{lemma.2.4.4}{Lemma\nobreakspace 2.4.4\null }), and $\Map(-,X_{\leq k})\simeq\Map(-,X)$ on $\Catn{k}$ (\lk{section*.72}{Lemma\nobreakspace 1.1.29\null \nobreakspace\textup{{\textup  {(iii)}}\null }}).
Hence $\pi$ lifts to $(\fCatn{k})_{/(X_{\leq k})_{\leq\bullet}}$ once we give a homotopy $(u_K)_k\circ\pi_k\simeq u'_k\circ i'$ of functors $(P')_k^{(\mathcal U')}\to X$.
Let $j_k\colon P_k\to P_n$ and $j'_k\colon P'_k\to P'_n$ be the structural functors, and let $\tau\colon\check{C}_L^{(k,\Gamma)}\to P_k$ be the functor that restricts to $i_{\mathcal U}$ on $P_k^{(\mathcal U)}$ and sends $f_i\mapsto\gamma_\Gamma$ and $g_i\mapsto\gamma_\Gamma^{-1}$.
By \lk{construction.10.6.7}{Construction\nobreakspace 10.6.7\null } and \lk{section*.1226}{Lemma\nobreakspace 10.6.10\null \nobreakspace\textup{{\textup  {(ii)}}\null }},
\[
  (u_K)_k\simeq u_n\circ j_k\circ\tau,
  \qquad
  u'_k\circ i'\simeq u_n\circ\Phi\circ j'_k\circ i'.
\]
It therefore suffices to prove that $j_k\circ\tau\circ\pi_k\simeq\Phi\circ j'_k\circ i'$ as functors from
\[
  (P')_k^{(\mathcal U')}\;\simeq\;P_k^{(\mathcal U)}\mathop{\amalg}_{B_\Gamma[S_B^{-1}]}G(\Lambda_{\mathrm{sub}})
\]
to $P_n$.
Both composites restrict to the same functor on $B_\Gamma[S_B^{-1}]$, because $B_\Gamma\to D$ and $B_\Gamma\to Q$ agree in $A$.
We compare them under $B_\Gamma[S_B^{-1}]$ on each of the two pieces.

\emph{Step~4: comparison on $P_k^{(\mathcal U)}$.}
By \lk{lemma.10.6.11}{Lemma\nobreakspace 10.6.11\null }, $P_k^{(\mathcal U)}$ is a localization of a subcategory $D^\circ$ of~$D$.
Both composites restrict to the functor $P_k^{(\mathcal U)}\to P_n$ induced by $D^\circ\to D\to A$: the first because $\pi_k$ and $\tau$ restrict to $\id$ and $i_{\mathcal U}$, and the second because $\Phi$ restricts to the canonical functor on~$D$.

\emph{Step~5: comparison on $G(\Lambda_{\mathrm{sub}})$.}
By \lk{section*.1211}{Lemma\nobreakspace 10.5.2\null \nobreakspace\textup{{\textup  {(iii)}}\null }}, $G(c_0)\simeq Q[S_Q^{-1}]$, and we let $\kappa\colon G(c_0)\to P_n$ be the canonical functor under $B_\Gamma[S_B^{-1}]$.

The first composite restricts to $\kappa\circ G(\lambda_1)$, where $\lambda_1\colon\Lambda_{\mathrm{sub}}\xrightarrow{\bar\pi}\Lambda_{\mathrm{Cech}}\to c_0$.
To see this, recall that the occurrence $Q\to A$ was chosen at the point $e\in\Gamma$ that represents $\gamma_\Gamma$ and $\tilde\partial_k(\Gamma)$, so it carries the top cell of $C_\Gamma$, with its boundary, to $\gamma(e)$ (\lk{definition.7.1.21}{Definition\nobreakspace 7.1.21\null }, \lk{proposition.3.3.4}{Proposition\nobreakspace 3.3.4\null }).
Hence $\kappa\circ G(\Lambda_{\mathrm{Cech}}\to c_0)$ sends every $f_i$ to the image of $\gamma_\Gamma$ in $P_n$ and, for $p=1$, every $g_i$ to the image of $\gamma_\Gamma^{-1}$, as $j_k\circ\tau$ does.

The second composite restricts to $\kappa\circ G(\lambda_2)$, where $\lambda_2\colon\Lambda_{\mathrm{sub}}\to D_0[S_0^{-1}]\xrightarrow{\lambda}c_0$ is induced by $(D_0)_{\leq p}\to D_0$, which inverts $e^\pm$ for $p=1$ because $e^\pm\in S_0$.
This holds because $\Phi$ restricts on $Q'$ to $\phi_0$ followed by $Q[S_Q^{-1}]\to P_n$, and $\phi_0$ is induced by $F_b(\lambda)$.

Since $c_0$ is terminal (\lk{section*.74}{Lemma\nobreakspace 1.1.29\null \nobreakspace\textup{{\textup  {(v)}}\null }}), the space of functors $\Lambda_{\mathrm{sub}}\to c_0$ under $\partial c_p$ is contractible.
Thus $\lambda_1\simeq\lambda_2$ under $\partial c_p$, and $G(\lambda_1)\simeq G(\lambda_2)$ under $B_\Gamma[S_B^{-1}]$.
Gluing over $B_\Gamma[S_B^{-1}]$ yields the required homotopy.

By \lk{lemma.10.6.4}{Lemma\nobreakspace 10.6.4\null }, $K_L^{(k,\Gamma)}$ is a retract of $(P')^{(\mathcal U')}$ in $(\fCatn{k})_{/(X_{\leq k})_{\leq\bullet}}$.
\end{proof}

\needspace{7\baselineskip}
\begin{proposition}[One-generator-at-a-time descent]
\label{prop:unival-one-gen-descent}
Let $n\geq1$, let $X\in\Mol_n$, and let $0\leq k\leq n-1$.
Assume that $w_{(P_{A,S})_{\leq k}}\in\mathcal W^{\mathrm{res}}_X$ for every $k$-finite localization presentation $(r,S)$ of $X$ (\lk{definition.10.6.2}{Definition\nobreakspace 10.6.2\null }, \lk{definition.10.6.3}{Definition\nobreakspace 10.6.3\null }).
Then for every $k$-finite localization presentation $(r\colon A\actto X,S)$ of $X$ with $P:=P_{A,S}$ and every finite set $\mathcal U\subseteq\pi_0\Gen_k(A)$ of contractible components, the weight $w_{P^{(\mathcal U)}}$ belongs to $\mathcal W^{\mathrm{res}}_X$ (\lk{construction.10.6.6}{Construction\nobreakspace 10.6.6\null }).
\end{proposition}
\begin{proof}[prf:unival-one-gen-descent]
We induct on the cardinality of $\mathcal U$, for all $k$-finite localization presentations at once.
For $\mathcal U=\varnothing$, \lk{section*.1222}{Lemma\nobreakspace 10.6.8\null \nobreakspace\textup{{\textup  {(ii)}}\null }} and the hypothesis give $w_{P^{(\varnothing)}}\simeq w_{P_{\leq k}}\in\mathcal W^{\mathrm{res}}_X$.
Otherwise, choose $\Gamma\in\mathcal U$, and put $\mathcal U':=\mathcal U\setminus\{\Gamma\}$.
By \lk{section*.1223}{Lemma\nobreakspace 10.6.8\null \nobreakspace\textup{{\textup  {(iii)}}\null }} and closure of $\mathcal W^{\mathrm{res}}_X$ under countable colimits, it suffices to show that $w_{K_L^{(k,\Gamma)}}\in\mathcal W^{\mathrm{res}}_X$ for every $L\geq0$.
If $\Gamma\notin S_k$ and $L=0$, then $K_0^{(k,\Gamma)}\simeq P^{(\mathcal U')}$ (\lk{section*.1222}{Lemma\nobreakspace 10.6.8\null \nobreakspace\textup{{\textup  {(ii)}}\null }}), and the induction hypothesis applies.
In all other cases, \lk{lemma.10.6.10}{Lemma\nobreakspace 10.6.10\null } gives a $k$-finite localization presentation $(r',S')$ in which $\mathcal U'$ is a set of contractible components.
The induction hypothesis gives $w_{(P')^{(\mathcal U')}}\in\mathcal W^{\mathrm{res}}_X$, and $w_{K_L^{(k,\Gamma)}}$ is a retract of it by \lk{lemma.10.6.12}{Lemma\nobreakspace 10.6.12\null }.
\end{proof}

\begin{proposition}[Resolution at every level]
\label{prop:unival-level-resolution}
Let $n\geq1$ and $X\in\Mol_n$.
For every $-1\leq m\leq n-1$ and every $m$-finite localization presentation $(r\colon A\actto X,S)$ of $X$ (\lk{definition.10.6.3}{Definition\nobreakspace 10.6.3\null }), the weight $w_{(P_{A,S})_{\leq m}}$ belongs to $\mathcal W^{\mathrm{res}}_X$ (\lk{definition.10.6.1}{Definition\nobreakspace 10.6.1\null }, \lk{definition.10.6.2}{Definition\nobreakspace 10.6.2\null }).
\end{proposition}
\begin{proof}[prf:unival-level-resolution]
Put $P:=P_{A,S}$.
We argue by downward induction on~$m$.

\emph{Base case $m=n-1$.}
For every $(R,\nu)\in\Res_{\Luniv}(X)$, the decomposition $[n]=[n-1]\amalg_{\{n-1\}}[1]$ gives the pullback
\[
  \Map_{\fCatn{n}}(P,R)
  \;\simeq\;
  \Map_{\fCatn{n-1}}(P_{\leq n-1},R_{\leq n-1})
  \mathop{\times}_{\Map(P_{n-1},R_n)}
  \Map(P_n,R_n).
\]
Take fibres over $u_{r,S}\colon P\to X_{\leq\bullet}$ along $\nu_*$.
Since $\nu_n\colon R_n\xrightarrow{\simeq}X$ is an equivalence, the fibres of $(\nu_n)_*$ on $\Map(P_n,R_n)$ and on $\Map(P_{n-1},R_n)$ are contractible.
Hence $\Map_{\Res_{\Luniv}(X)}(P,R)\xrightarrow{\simeq}w_{P_{\leq n-1}}(R,\nu)$ naturally in $(R,\nu)$, and $w_{P_{\leq n-1}}\in\mathcal W^{\mathrm{res}}_X$.

\emph{Induction step.}
Let $-1\leq m\leq n-2$, put $k:=m+1$, and assume the assertion for~$k$.
An $m$-finite localization presentation $(r,S)$ is $k$-finite, and $\mathcal U:=\pi_0\Gen_k(A)$ is a finite set of contractible components.
By \lk{proposition.10.6.13}{Proposition\nobreakspace 10.6.13\null }, $w_{P^{(\mathcal U)}}\in\mathcal W^{\mathrm{res}}_X$, and $w_{P_{\leq m}}\simeq w_{P^{(\mathcal U)}}$ by \lk{section*.1222}{Lemma\nobreakspace 10.6.8\null \nobreakspace\textup{{\textup  {(ii)}}\null }}.
\end{proof}

\section{The Localization Formula}\label{sec:unival-localization-formula}

A localization presentation $(r\colon A\actto X,S)$ for which the generator spaces of $A$ are discrete is $(-1)$-finite, and \lk{proposition.10.6.14}{Proposition\nobreakspace 10.6.14\null } then resolves the constant weight.
If the generator spaces of $X$ are discrete, then $(\id_X,\varnothing)$ is such a presentation.
A saturation argument then shows that countably many localization presentations form an initial subcategory of the roofs over~$X$ (\lk{lemma.10.7.2}{Lemma\nobreakspace 10.7.2\null }), which proves the main theorem of this chapter (\lk{theorem.10.7.3}{Theorem\nobreakspace 10.7.3\null }).

\begin{lemma}[The terminal weight is resolved]
\label{lem:unival-terminal-weight-resolved}
Let $n\geq1$, and let $X\in\Mol_n$ have a localization presentation $(r\colon A\actto X,S)$ for which the generator spaces of $A$ are discrete (\lk{definition.10.3.1}{Definition\nobreakspace 10.3.1\null }).
Then $\const_\ast\in\mathcal W^{\mathrm{res}}_X$ (\lk{definition.10.6.2}{Definition\nobreakspace 10.6.2\null }).
\end{lemma}
\begin{proof}[prf:unival-terminal-weight-resolved]
The generator spaces of $A$ have the homotopy type of finite CW complexes (\lk{section*.321}{Theorem\nobreakspace 3.4.7\null \nobreakspace\textup{{\textup  {(i)}}\null }}), so they are finite.
Hence $(r,S)$ is $(-1)$-finite (\lk{definition.10.6.3}{Definition\nobreakspace 10.6.3\null }), and \lk{proposition.10.6.14}{Proposition\nobreakspace 10.6.14\null } at $m=-1$ gives $\const_\ast=w_{(P_{A,S})_{\leq-1}}\in\mathcal W^{\mathrm{res}}_X$ (\lk{definition.10.6.1}{Definition\nobreakspace 10.6.1\null }).
\end{proof}

\begin{lemma}[Countable saturation of corepresentable weights]
\label{lem:unival-countable-roof-saturation}
Let $\mathcal R$ be a locally small $\infty$-category that is small in $\mathcal U_1$ (\lk{convention.1.1.1}{Convention\nobreakspace 1.1.1\null }), and let $\mathcal A$ be a small set of objects of $\mathcal R$.
Suppose that $\const_\ast$ belongs to the smallest full subcategory of $\Fun(\mathcal R,\Spa)$ that contains the functors $h_A:=\Map_{\mathcal R}(A,-)$ for $A\in\mathcal A$ and is closed under countable colimits and retracts.
Then there is a countable subset $\mathcal A_0\subseteq\mathcal A$ such that every full subcategory of $\mathcal R$ containing $\mathcal A_0$ is initial.
\end{lemma}
\begin{proof}[prf:unival-countable-roof-saturation]
\emph{Step~1: a countable set of generators.}
For a subset $\mathcal A'\subseteq\mathcal A$, let $\mathcal W_{\mathcal A'}\hookrightarrow\Fun(\mathcal R,\Spa)$ be the smallest full subcategory that contains $h_A$ for $A\in\mathcal A'$ and is closed under countable colimits and retracts.
Let $\mathcal W$ be the union of the subcategories $\mathcal W_{\mathcal A'}$ over all countable subsets $\mathcal A'\subseteq\mathcal A$.
It is closed under retracts, because each $\mathcal W_{\mathcal A'}$ is.
The values of a countable diagram in $\mathcal W$ lie in a single $\mathcal W_{\mathcal A'}$, where $\mathcal A'$ is a countable union of countable subsets, so $\mathcal W$ is closed under countable colimits.
Since $h_A\in\mathcal W_{\{A\}}$ for every $A\in\mathcal A$, the hypothesis gives $\const_\ast\in\mathcal W$, and hence $\const_\ast\in\mathcal W_{\mathcal A_0}$ for a countable subset $\mathcal A_0\subseteq\mathcal A$.

\emph{Step~2: initiality.}
Let $i\colon\mathcal J\hookrightarrow\mathcal R$ be a full subcategory containing $\mathcal A_0$.
Postcomposition with the inclusion $\Spa\hookrightarrow\widehat{\Spa}$ into $\mathcal U_1$-small spaces preserves small colimits, retracts, and $\const_\ast$.
We may therefore regard $\mathcal W_{\mathcal A_0}$ as a subcategory of $\Fun(\mathcal R,\widehat{\Spa})$ and use the left Kan extension $i_!\dashv i^*$ between $\Fun(\mathcal J,\widehat{\Spa})$ and $\Fun(\mathcal R,\widehat{\Spa})$.
The functor $i_!$ carries the functor corepresented by $A\in\mathcal J$ to $h_A$, and $i^*h_A$ is corepresented by $A$ because $i$ is fully faithful.
Hence the counit $i_!i^*h_A\to h_A$ is an equivalence for $A\in\mathcal A_0$.
Both $i_!i^*$ and the identity preserve colimits, so the counit is an equivalence on all of $\mathcal W_{\mathcal A_0}$, and in particular on $\const_\ast$.
Evaluating $i_!i^*\const_\ast\simeq\const_\ast$ at $R\in\mathcal R$ gives $\abs{(i\downarrow R)}\simeq\ast$, so $i$ is initial by \lk{section*.3053}{Proposition\nobreakspace A.1.3\null \nobreakspace\textup{{\textup  {(ii)}}\null }}.
\end{proof}

\needspace{17\baselineskip}
\begin{theorem}[The Localization Formula for Univalent Completion]
\label{thm:unival-localization-formula}
Let $n\geq0$, and let $X\in\Mol_n$ have a localization presentation $(A_0\actto X,S_0)$ for which the generator spaces of $A_0$ are discrete (\lk{definition.10.3.1}{Definition\nobreakspace 10.3.1\null }), such as $(\id_X,\varnothing)$ when the generator spaces of $X$ are discrete, for example when $X\in\Theta_n$.
Then the inclusion $\Res_{\mathrm{loc}}(X)\hookrightarrow\Res_{\Luniv}(X)$ is initial.
For every Segal presheaf $F\in\Seg(\Mol_n^+)$, there is an equivalence, natural in $F$,
\[
  \colim_{(r\colon A\actto X,\,S)\in\Res_{\mathrm{loc}}(X)^{\op}}
  F(A)_{S\textup{-inv}}
  \xrightarrow{\;\simeq\;}
  (\Luniv F)(X)
\]
(\lk{definition.10.2.9}{Definition\nobreakspace 10.2.9\null }).
Its component at $(r,S)$ sends $x$ to the unique functor $X\to\Luniv F$ whose restriction along $r$ is the image of $x$ under the completion unit $F(A)\to(\Luniv F)(A)$.
In particular, its component at $(\id_X,\varnothing)$ is the completion unit $F(X)\to(\Luniv F)(X)$.
\end{theorem}
\begin{proof}[prf:unival-localization-formula]
\emph{Step~1: initiality.}
For $n=0$, we have $X=c_0$ and $\Res_{\mathrm{loc}}(X)\simeq\Res_{\Luniv}(X)\simeq\ast$.
Let $n\geq1$.
The $\infty$-category $\Res_{\Luniv}(X)$ is locally small and small in $\mathcal U_1$ (\lk{convention.1.1.1}{Convention\nobreakspace 1.1.1\null }), and the localization presentations of $X$ have a small set $\mathcal A$ of representatives (\lk{lemma.10.3.2}{Lemma\nobreakspace 10.3.2\null }).
By \lk{lemma.10.7.1}{Lemma\nobreakspace 10.7.1\null }, the hypothesis of \lk{lemma.10.7.2}{Lemma\nobreakspace 10.7.2\null } holds, and hence every full subcategory that contains $\mathcal A$ is initial.

\emph{Step~2: the colimit.}
We regard $(r,S)\mapsto F(A)_{S\textup{-inv}}$ as the functor
\[
  \Res_{\mathrm{loc}}(X)^{\op}\longrightarrow\Spa,
  \qquad
  (r,S)\longmapsto\Map_{\fCatn{n}}\bigl(P_{A,S},\Flag(F)\bigr)\;\simeq\;F(A)_{S\textup{-inv}}
\]
(\lk{proposition.10.2.10}{Proposition\nobreakspace 10.2.10\null }).
By Step~1, restriction to $\Res_{\mathrm{loc}}(X)^{\op}$ does not change the colimit of \lk{proposition.10.1.7}{Proposition\nobreakspace 10.1.7\null }, which gives the asserted equivalence.

\emph{Step~3: the components.}
Let $x\in F(A)_{S\textup{-inv}}$ correspond to $\varphi\colon P_{A,S}\to\Flag(F)$.
Its image in $(\Luniv F)(X)$ is $\varphi_n\circ(u_{r,S})_n^{-1}\colon X\simeq A[S^{-1}]\to\Luniv F$ (\lk{proposition.10.1.7}{Proposition\nobreakspace 10.1.7\null }).
The restriction of this functor along $r$ is the restriction of $\varphi_n$ to $A$, which is the image of $x$ under the completion unit (\lk{lemma.10.1.6}{Lemma\nobreakspace 10.1.6\null }).
It is unique because restriction along $A\to A[S^{-1}]$ is a monomorphism (\lk{section*.1173}{Lemma\nobreakspace 10.2.3\null \nobreakspace\textup{{\textup  {(i)}}\null }}).
\end{proof}

Since $\Luniv F$ is determined by its restriction to $\Theta_n$, the case $X\in\Theta_n$ determines the univalent completion of~$F$.
The formula in fact holds at every molecule: \lk{corollary.22.3.11}{Corollary\nobreakspace 22.3.11\null } uses convex geometry to present an arbitrary molecule as a localization of one with discrete generator spaces.

\begin{example}[Objects of the completion in dimension one]
\label{ex:unival-dimension-one}
Let $n=1$ and $X=c_0$.
The $1$-molecules are the linear orders $[m]$ (\lk{corollary.3.3.21}{Corollary\nobreakspace 3.3.21\null }), and $[m]$ has a unique localization presentation over $c_0$, in which all its generating arrows are inverted.
The flag of this presentation has the levels $\{0,\ldots,m\}$ and $c_0$.
Thus $\Res_{\mathrm{loc}}(c_0)$ is equivalent to the category of nonempty finite sets.

For every nonempty finite set $E$, the pairs of $[m]\in\Delta$ and a map $\{0,\ldots,m\}\to E$ form the category of simplices of the contractible simplicial set $[m]\mapsto E^{m+1}$.
Hence the functor $\Delta\to\Res_{\mathrm{loc}}(c_0)$, $[m]\mapsto\{0,\ldots,m\}$, is initial, and \lk{theorem.10.7.3}{Theorem\nobreakspace 10.7.3\null } gives
\[
  (\Luniv F)(c_0)\;\simeq\;\colim_{[m]\in\Delta^{\op}}F([m])_{\textup{inv}},
\]
where $F([m])_{\textup{inv}}\subseteq F([m])$ is the space of chains of $m$ invertible arrows of~$F$.
This is Rezk's description of the objects of the completion \cite[{\S14}]{Rez00}.
\end{example}

\begin{corollary}[Countably many presentations suffice]
\label{cor:unival-countable-presentations}
Let $X$ be as in \lk{theorem.10.7.3}{Theorem\nobreakspace 10.7.3\null }.
There is a full subcategory $\mathcal J\hookrightarrow\Res_{\mathrm{loc}}(X)$ spanned by countably many objects, including $(\id_X,\varnothing)$, such that $\mathcal J\hookrightarrow\Res_{\Luniv}(X)$ is initial.
For every $F\in\Seg(\Mol_n^+)$, the equivalence of \lk{theorem.10.7.3}{Theorem\nobreakspace 10.7.3\null } restricts to an equivalence
\[
  \colim_{(r\colon A\actto X,\,S)\in\mathcal J^{\op}}
  F(A)_{S\textup{-inv}}
  \xrightarrow{\;\simeq\;}
  (\Luniv F)(X).
\]
\end{corollary}
\begin{proof}[prf:unival-countable-roofs]
For $n=0$, take $\mathcal J=\Res_{\mathrm{loc}}(X)\simeq\ast$.
For $n\geq1$, \lk{lemma.10.7.2}{Lemma\nobreakspace 10.7.2\null } applies as in the proof of \lk{theorem.10.7.3}{Theorem\nobreakspace 10.7.3\null } and gives a countable set $\mathcal A_0$ of localization presentations.
Let $\mathcal J$ be the full subcategory spanned by $\mathcal A_0$ and $(\id_X,\varnothing)$.
It is initial in $\Res_{\Luniv}(X)$, so the colimits over $\mathcal J^{\op}$ and over $\Res_{\mathrm{loc}}(X)^{\op}$ both agree with the colimit of \lk{proposition.10.1.7}{Proposition\nobreakspace 10.1.7\null }.
\end{proof}

\endgroup 

\part{PL Stratified Spaces}
\begingroup 
\nn{}

\chapter{PL stratified spaces}\label{chap:conical-spaces}

A conically-PL stratified space is a partitioned polyhedron (\lk{definition.11.2.1}{Definition\nobreakspace 11.2.1\null }) that admits at every point a basic chart with a compact conically-PL link of lower dimension (\lk{definition.11.2.26}{Definition\nobreakspace 11.2.26\null }).
These spaces and their stratified PL maps form the category $\PLStrat$.
Polyhedra with a topological stratification that admits a compatible triangulation form the naive category $\plStrat$ (\lk{definition.11.2.11}{Definition\nobreakspace 11.2.11\null }).
Every stratum of an object of $\PLStrat$ is a PL manifold with boundary, and $\dim S<\dim S'$ for all strata $S\neq S'$ with $S\cap\overline{S'}\neq\varnothing$ (\lk{proposition.11.2.31}{Proposition\nobreakspace 11.2.31\null }).
The functor $\PLStrat\to\plStrat$ is fully faithful with replete essential image (\lk{corollary.11.2.32}{Corollary\nobreakspace 11.2.32\null }).
For compact $L$, punctured cones split as products $\Cone(L)\setminus\{0\}\simeq_{\PL}\R\times L$ (\lk{lemma.11.2.23}{Lemma\nobreakspace 11.2.23\null }), and $\Cone(L)$ shrinks onto $\Cone_{<\varepsilon}(L)$ (\lk{lemma.11.2.24}{Lemma\nobreakspace 11.2.24\null }).
The category $\PLStrat$ is closed under products and under joins of compact objects, with $\Cone(L)\times\Cone(N)\simeq_{\PL}\Cone(L*N)$ for compact $L,N\in\PLStrat$ (\lk{proposition.11.4.3}{Proposition\nobreakspace 11.4.3\null }).
It contains the standardly stratified simplices $\DSt{k}$ (\lk{lemma.11.4.7}{Lemma\nobreakspace 11.4.7\null }), face-stratified orthants (\lk{lemma.11.4.8}{Lemma\nobreakspace 11.4.8\null }), and coarsening cylinders (\lk{theorem.11.4.11}{Theorem\nobreakspace 11.4.11\null }).
If a partitioned polyhedron $Z$ with connected pieces satisfies $\R^d\times Z\in\PLStrat$, then $Z\in\PLStrat$ (\lk{lemma.11.3.9}{Lemma\nobreakspace 11.3.9\null }, \lk{corollary.11.3.10}{Corollary\nobreakspace 11.3.10\null }).
The proof uses labelled tangent quotients at generic points (\lk{theorem.11.3.6}{Theorem\nobreakspace 11.3.6\null }).
Finally, a finite-dimensional triangulated partition belongs to $\PLStrat$ if it is, near each of its points $x$, a piecewise product with a manifold of dimension at least that of the piece containing $x$ (\lk{proposition.11.5.11}{Proposition\nobreakspace 11.5.11\null }).

This chapter relies on \lk{section.A.11}{Section\nobreakspace A.11\null } of the literature appendix.

\section{Polyhedra, cones, and classical PL foundations}\label{sec:sp-conventions}

\subsection{Simplicial complexes and geometric realization}\label{subsec:sp-simplicial-complexes}

\begin{definition}[Simplicial complexes]
\label{def:simplicial-complex}
A \emph{simplicial complex} is a pair $K=(S,\mathcal F)$ of a set $S$ of \emph{vertices} and a collection $\mathcal F$ of nonempty finite subsets of $S$, the \emph{simplices}, such that $\{s\}\in\mathcal F$ for every $s\in S$ and every nonempty subset of a simplex is a simplex.
Write $\sigma\in K$ for $\sigma\in\mathcal F$.
The \emph{dimension} of $\sigma\in K$ is $\dim\sigma=\abs{\sigma}-1$.
A \emph{simplicial map} $f\colon(S,\mathcal F)\to(T,\mathcal G)$ is a function $f\colon S\to T$ such that, for every $\sigma\in\mathcal F$, $f(\sigma)\in\mathcal G$; these form the category $\SimpComp$.
A \emph{subcomplex} of $K$ is a simplicial complex $(S_0,\mathcal F_0)$ with $\mathcal F_0\subseteq\mathcal F$ and $S_0=\bigcup_{\sigma\in\mathcal F_0}\sigma$.
The \emph{empty complex} is $(\varnothing,\varnothing)$.
\end{definition}

\begin{definition}[Face and order-complex functors]
\label{def:face-order-functors}
Write $\Poset$ for the category of posets and monotone maps.
Define functors $\Face\colon\SimpComp\to\Poset$ and $\operatorname{Ord}\colon\Poset\to\SimpComp$ by
\begin{equations*}[rCl1l]
  \Face(S,\mathcal F) & = & (\mathcal F,\subseteq), & \Face(f)(\sigma)=f(\sigma),\\
  \operatorname{Ord}(P) & = & \bigl(P,\{\text{nonempty finite chains in }P\}\bigr), & \operatorname{Ord}(g)(p)=g(p).
\end{equations*}
For each poset $P$, define the monotone map $\max\colon\Face\operatorname{Ord}(P)\to P$, $\sigma\mapsto\max\sigma$.
\end{definition}

\begin{definition}[Local finiteness]
\label{def:local-finiteness}
A simplicial complex is \emph{locally finite} if each vertex belongs to finitely many simplices; a poset $P$ is \emph{locally finite} if, for every $p\in P$, both $P_{<p}=\{r\in P:r<p\}$ and $P_{>p}=\{r\in P:p<r\}$ are finite.
Write $\SimpComp_{\lfin}$ and $\Poset_{\lfin}$ for the corresponding full subcategories.
\end{definition}

\needspace{8\baselineskip}
\begin{construction}[Geometric realization]
\label{con:realization}
For a nonempty finite set $\sigma$, put
\[
  \Delta^\sigma=\Bigl\{(t_s)_{s\in\sigma}\in\R_{\geq0}^\sigma:\sum_{s\in\sigma}t_s=1\Bigr\},
  \qquad
  \partial\Delta^\sigma=\bigcup_{\varnothing\neq\tau\subsetneq\sigma}\Delta^\tau,
\]
with face inclusions extending coordinates by zero.
For a set $S$, write $\R^{(S)}\subseteq\R^S$ for the finitely supported vectors.
For $K=(S,\mathcal F)$, its \emph{geometric realization} is
\[
  \abs{K}=\Bigl\{t\in\R_{\geq0}^{(S)}:\sum_{s\in S}t_s=1,\ \supp(t)\in\mathcal F\Bigr\},
  \qquad
  \supp(t)=\{s\in S:t_s>0\},
\]
equipped with the final topology from the inclusions $\Delta^\sigma\to\abs{K}$ ($\sigma\in\mathcal F$).
A simplicial map $f\colon K\to L$ induces $\abs{f}(t)_u=\sum_{f(s)=u}t_s$ for each vertex $u$ of $L$, defining $\abs{-}\colon\SimpComp\to\Top$.
Associated to $K=(S,\mathcal F)$ are the following data:
\begin{enumerate}[label=\textup{(\arabic*)}]
  \item the \emph{carrier map} $\car\colon\abs{K}\to\Face(K)$, $t\mapsto\supp(t)$;
  \item for each $\sigma\in\mathcal F$, the \emph{relative simplex interior} $\relint\Delta^\sigma=\car^{-1}(\sigma)$;
  \item the \emph{face partition} of $\abs{K}$ into the sets $\relint\Delta^\sigma$ ($\sigma\in\mathcal F$), called the \emph{face stratification} when $K$ is locally finite;
  \item for each vertex $v\in S$, the \emph{open vertex star} $\ost(v,K)=\{t\in\abs{K}:t_v>0\}$.
\end{enumerate}
Write $\abs{P}=\abs{\operatorname{Ord}(P)}$ and $\Delta^n=\Delta^{\{0,\ldots,n\}}$.
\end{construction}

\begin{lemma}[Locally finite closed covers]
\label{lem:sp-lf-closed-cover}
For every $K=(S,\mathcal F)\in\SimpComp_{\lfin}$, the closed simplices $\Delta^\sigma$ ($\sigma\in K$) form a locally finite closed cover of $\abs{K}$, every subcomplex of $K$ has closed realization, and every open vertex star $\ost(v,K)=\{x\in\abs{K}:x_v>0\}$ ($v\in S$) is open in $\abs{K}$ (compare \cite[{\S2, p.~2}]{Bry01}).
\end{lemma}
\begin{proof}[prf:sp-lf-closed-cover]
Let $K_0\subseteq K$ be a subcomplex.
For every $\sigma\in K$, the intersection $\abs{K_0}\cap\Delta^\sigma$ is the finite union of closed faces $\Delta^\tau$ over $\tau\in K_0$ with $\tau\subseteq\sigma$, hence is closed in $\Delta^\sigma$.
By the final topology of \lk{construction.11.1.4}{Construction\nobreakspace 11.1.4\null }, $\abs{K_0}$ is closed in $\abs{K}$; in particular, every closed simplex $\Delta^\sigma$ is closed.
For every $t\in\abs{K}$, choose a vertex $v\in\supp(t)$.
The open vertex star $\ost(v,K)=\{x\in\abs{K}:x_v>0\}$ meets each $\Delta^\sigma$ in an open subset (empty if $v\notin\sigma$), so $\ost(v,K)$ is an open neighbourhood of $t$ in $\abs{K}$.
It meets $\Delta^\sigma$ only when $v\in\sigma$, which holds for finitely many $\sigma\in K$ by \lk{definition.11.1.3}{Definition\nobreakspace 11.1.3\null }.
\end{proof}

\subsection{Polyhedra, links, and homogeneous cones}\label{sec:polyhedra}

\begin{definition}[Polyhedra and triangulations]
\label{def:polyhedra}
A \emph{triangulation} $(K,t)$ of a topological space $X$ consists of $K\in\SimpComp_{\lfin}$ and a homeomorphism $t\colon\abs{K}\to X$.
A triangulation $(K,t)$ \emph{refines} $(L,u)$ if $u^{-1}t$ maps every simplex of $K$ affinely into a simplex of $L$.
Equivalence of triangulations is the equivalence relation generated by refinement.
A \emph{polyhedron} is a topological space $X$ equipped with an equivalence class of triangulations, called its \emph{PL structure}; a \emph{triangulation of the polyhedron $X$} means a triangulation in this equivalence class.
A \emph{closed subpolyhedron} $A\subseteq X$ is $t(\abs{K_0})$ for a subcomplex $K_0\subseteq K$ of a triangulation $(K,t)$ of $X$.
\end{definition}

\begin{definition}[PL maps]
\label{def:sp-pl-maps}
Let $X$ and $Y$ be polyhedra (\lk{definition.11.1.6}{Definition\nobreakspace 11.1.6\null }).
A continuous map $f\colon X\to Y$ is \emph{PL} if there exist triangulations $(K,t)$ of $X$ and $(L,u)$ of $Y$ such that $u^{-1}ft$ maps every simplex of $K$ affinely into a simplex of $L$.
Polyhedra and PL maps form the category $\Poly$.
A \emph{PL isomorphism} is an isomorphism in $\Poly$; write $f\colon X\xrightarrow{\cong}Y$ for a specific PL isomorphism and $X\simeq_{\PL}Y$ if one exists.
\end{definition}

\begin{definition}[Barycentric subdivision]
\label{def:sp-barycentric-subdivision}
For a simplicial complex $K$, its \emph{barycentric subdivision} is $\sd K=\operatorname{Ord}\Face(K)$ (\lk{definition.11.1.2}{Definition\nobreakspace 11.1.2\null }).
The \emph{barycentric map} $\beta_K\colon\abs{\sd K}\to\abs{K}$ is the simplexwise affine map sending each vertex $\sigma\in\Face(K)$ to the barycentre $b_\sigma=\abs{\sigma}^{-1}\sum_{s\in\sigma}e_s\in\Delta^\sigma$.
\end{definition}

\begin{lemma}[Barycentric subdivision is a homeomorphism and a PL isomorphism]
\label{lem:sp-barycentric-subdivision}
For every simplicial complex $K$, the barycentric map $\beta_K\colon\abs{\sd K}\to\abs{K}$ (\lk{definition.11.1.8}{Definition\nobreakspace 11.1.8\null }) is a homeomorphism.
When $K$ is locally finite (\lk{definition.11.1.3}{Definition\nobreakspace 11.1.3\null }), $\sd K$ is locally finite and $\beta_K$ is a PL isomorphism (\lk{definition.11.1.7}{Definition\nobreakspace 11.1.7\null }).
\end{lemma}
\begin{proof}[prf:sp-barycentric-subdivision]
For $\sigma\in K$, let $\sd\sigma\subseteq\sd K$ be the subcomplex of chains of nonempty faces of $\sigma$.
The map $\beta_K$ sends the simplex of a chain $A_0\subsetneq\cdots\subsetneq A_r$ affinely onto the simplex spanned by $b_{A_0},\ldots,b_{A_r}$, and these simplices form the barycentric first derived of $\Delta^\sigma$ (\lk{proposition.A.11.12}{Proposition\nobreakspace A.11.12\null }).
Hence $\beta_K$ restricts to a simplicial isomorphism from $\abs{\sd\sigma}$ onto this subdivision of $\Delta^\sigma$, compatibly with passage to faces.
These homeomorphisms $\abs{\sd\sigma}\xrightarrow{\cong}\Delta^\sigma$ glue to a homeomorphism $\beta_K\colon\abs{\sd K}\xrightarrow{\cong}\abs{K}$ by the final topologies of \lk{construction.11.1.4}{Construction\nobreakspace 11.1.4\null }.
When $K\in\SimpComp_{\lfin}$, every $\sigma\in K$ has finitely many nonempty faces and finitely many cofaces, so $\sigma$ lies in finitely many chains of $\Face(K)$.
Hence $\sd K\in\SimpComp_{\lfin}$, and $\beta_K$ is a PL isomorphism by \lk{definition.11.1.6}{Definition\nobreakspace 11.1.6\null } and \lk{definition.11.1.7}{Definition\nobreakspace 11.1.7\null }.
\end{proof}

\begin{lemma}[Local dimension is independent of the triangulation]
\label{lem:sp-local-dimension-well-defined}
Let $X$ be a polyhedron (\lk{definition.11.1.6}{Definition\nobreakspace 11.1.6\null }) and let $x\in X$.
For every triangulation $(K,t)$ of $X$, the quantity
\[
  \max\{\dim\sigma:\sigma\in K,\ x\in t(\Delta^\sigma)\}
\]
is finite and independent of $(K,t)$.
\end{lemma}
\begin{proof}[prf:sp-local-dimension-well-defined]
By \lk{definition.11.1.3}{Definition\nobreakspace 11.1.3\null }, the carrier of $t^{-1}(x)$ has finitely many cofaces, so the maximum is finite.
Let $(K',t')$ refine $(K,t)$.
Every $\sigma'\in K'$ maps affinely into some $\sigma\in K$, so $\dim\sigma'\leq\dim\sigma$, giving the upper bound for $(K',t')$.
Fix $\sigma\in K$ and $y\in t(\Delta^\sigma)$. Let $\sigma'$ be the carrier of $t'^{-1}(y)$.
The affine image $D=t^{-1}t'(\Delta^{\sigma'})$ lies in a simplex $\Delta^\tau$ and contains $t^{-1}(y)$ in its relative interior.
This point also lies in $\Delta^{\sigma\cap\tau}$.
Each barycentric coordinate of $\Delta^\tau$ outside $\sigma\cap\tau$ is nonnegative on $D$ and vanishes at $t^{-1}(y)$.
Expressing $t^{-1}(y)$ as a strictly positive convex combination of the vertices of $D$ shows that each such coordinate vanishes on all of $D$, so $D\subseteq\Delta^\sigma$.

Thus the simplices of $K'$ mapping into $\Delta^\sigma$ cover it.
Only finitely many occur, by compactness of $t'^{-1}t(\Delta^\sigma)$ and local finiteness (\lk{lemma.11.1.5}{Lemma\nobreakspace 11.1.5\null }).
Their top-dimensional images form a closed union containing the dense complement of the lower-dimensional images. Hence some top-dimensional image contains $t^{-1}(x)$ whenever $x\in t(\Delta^\sigma)$, giving the reverse inequality.
The maximum is therefore unchanged along every finite refinement zigzag (\lk{definition.11.1.6}{Definition\nobreakspace 11.1.6\null }).
\end{proof}

\begin{definition}[Local dimension and dimension]
\label{def:sp-local-dimension}
Let $X$ be a polyhedron and let $x\in X$.
The \emph{local dimension} $\dim_x X<\infty$ of $X$ at $x$ is the maximum of \lk{lemma.11.1.10}{Lemma\nobreakspace 11.1.10\null }, which is independent of the triangulation.
For $X\neq\varnothing$, the \emph{dimension} of $X$ is $\dim X=\sup_{x\in X}\dim_x X\in\Z_{\geq0}\cup\{\infty\}$.
For the empty polyhedron, put $\dim\varnothing=-1$.
\end{definition}

\begin{lemma}[Triangulations of compact polyhedra are finite]
\label{lem:sp-compact-triangulations}
For every compact polyhedron $X$ (\lk{definition.11.1.6}{Definition\nobreakspace 11.1.6\null }), every triangulation $(K,t)$ of $X$ is finite, and every PL map $f\colon X\to Y$ between compact polyhedra is simplexwise affine on finite triangulations of $X$ and $Y$.
\end{lemma}
\begin{proof}[prf:sp-compact-triangulations]
Let $(K,t)$ be a triangulation of $X$ with vertex set $S$.
By \lk{lemma.11.1.5}{Lemma\nobreakspace 11.1.5\null }, the open vertex stars $t(\ost(v,K))$ ($v\in S$) form an open cover of the compact space $X$.
For every $v\in S$, the point $t(v)$ lies only in $t(\ost(v,K))$, so every finite subcover includes all of $S$.
Hence $S$ and $K$ are finite, and the second assertion follows from \lk{definition.11.1.7}{Definition\nobreakspace 11.1.7\null }.
\end{proof}

\begin{lemma}[Locally finite refinements, extensions, and composition]
\label{lem:sp-lf-subdivisions-composition}
Let $X$, $Y$, and $Z$ be polyhedra (\lk{definition.11.1.6}{Definition\nobreakspace 11.1.6\null }).
\begin{enumerate}[label=\textup{(\roman*)}]
  \item\ilb{item:sp-lf-refinements-extensions} Every two triangulations of $X$ admit a common refinement, and for every subcomplex $K_0\subseteq K$ of $K\in\SimpComp_{\lfin}$, every locally finite subdivision of $K_0$ extends to a locally finite subdivision of $K$.
  \item\ilb{item:sp-lf-composition} If $f\colon X\to Y$ and $g\colon Y\to Z$ are PL maps (\lk{definition.11.1.7}{Definition\nobreakspace 11.1.7\null }), then $g\circ f\colon X\to Z$ is a PL map.
\end{enumerate}
\end{lemma}
\begin{proof}[prf:sp-lf-subdivisions-composition]
\emph{Assertion~\lk{section*.1240}{\textup{{\textup  {(i)}}\null }}.}
First suppose two triangulations refine a fixed triangulation. Within each fixed simplex their pairwise intersections form finitely many compact convex cells (\lk{proposition.A.11.5}{Proposition\nobreakspace A.11.5\null }).
The cells agree on shared faces and form a locally finite complex.
Subdivide the cells using a total order of their vertices (\lk{proposition.A.11.13}{Proposition\nobreakspace A.11.13\null }). This gives a common refinement.

For arbitrary triangulations of $X$, choose a refinement zigzag $T_0,\ldots,T_m$ between them (\lk{definition.11.1.6}{Definition\nobreakspace 11.1.6\null }).
Construct a common refinement $R_i$ of $T_0$ and $T_i$, starting with $R_0=T_0$.
If $T_i$ refines $T_{i+1}$, take $R_{i+1}=R_i$ by transitivity of affine refinement.
If $T_{i+1}$ refines $T_i$, take a common refinement of $R_i$ and $T_{i+1}$ by the construction over $T_i$.
Then $R_m$ is a common refinement of the two triangulations.
For a subcomplex $K_0\subseteq K$ with a prescribed locally finite subdivision, retain that subdivision on $K_0$ and proceed by induction on $\dim\sigma$ over the remaining simplices $\sigma\in K$: once $\partial\Delta^\sigma$ is finitely triangulated, cone that boundary triangulation to an interior point of $\Delta^\sigma$.
Because each original simplex is subdivided finitely and $K$ is locally finite, the resulting subdivision of $K$ is locally finite.

\emph{Assertion~\lk{section*.1241}{\textup{{\textup  {(ii)}}\null }}.}
Choose a triangulation $(L,u)$ of $Y$ refining both a target triangulation for $f$ and a source triangulation on which $g$ is simplexwise affine (\lk{section*.1240}{\textup{{\textup  {(i)}}\null }}).
Let $(K,t)$ be a triangulation of $X$ on which $f$ is simplexwise affine into a coarsening of $(L,u)$.
For each $\sigma\in K$, the image $f(t(\Delta^\sigma))$ is compact and therefore meets only finitely many simplices of $(L,u)$ (\lk{lemma.11.1.5}{Lemma\nobreakspace 11.1.5\null }).
Cutting $\Delta^\sigma$ by the inverse images of these finitely many simplices produces a locally finite complex of compact convex cells on $X$ (\lk{proposition.A.11.5}{Proposition\nobreakspace A.11.5\null }) agreeing on shared faces of $K$.
Subdividing this cell complex without new vertices under a global total vertex order (\lk{proposition.A.11.13}{Proposition\nobreakspace A.11.13\null }) yields a locally finite refinement of $(K,t)$ on whose simplices $g\circ f$ is affine.
\end{proof}

\begin{lemma}[PL maps are detected on closed simplices]
\label{lem:sp-pl-simplexwise}
Let $f\colon X\to Y$ be a continuous map of polyhedra, and let $(K,t)$ and $(L,u)$ be triangulations of $X$ and $Y$ (\lk{definition.11.1.6}{Definition\nobreakspace 11.1.6\null }).
Then $f$ is PL (\lk{definition.11.1.7}{Definition\nobreakspace 11.1.7\null }) if and only if, for every $\sigma\in K$, the restriction $u^{-1}ft|_{\Delta^\sigma}$ is a PL map of Euclidean polyhedra (\lk{proposition.A.11.19}{Proposition\nobreakspace A.11.19\null }) into $\abs{L_\sigma}$ for a finite subcomplex $L_\sigma\subseteq L$.
In this case, some triangulation $(K',t')$ of $X$ refining $(K,t)$ has $u^{-1}ft'$ affine on every simplex of $K'$ into a simplex of $L$.
\end{lemma}
\begin{proof}[prf:sp-pl-simplexwise]
A continuous map between realizations of finite complexes that is affine on each member of a finite cover of its source by compact convex cells has as graph a finite union of compact convex cells, so it is a PL map of Euclidean polyhedra.
Every compact subset of the realization of a locally finite complex meets only finitely many closed simplices (\lk{lemma.11.1.5}{Lemma\nobreakspace 11.1.5\null }), so it lies in the realization of a finite subcomplex.

Suppose that $f$ is PL, with $u_0^{-1}ft_0$ simplexwise affine for triangulations $(K_0,t_0)$ of $X$ and $(L_0,u_0)$ of $Y$.
Choose common refinements $(R,r)$ of $(K,t)$ and $(K_0,t_0)$, and $(M,m)$ of $(L,u)$ and $(L_0,u_0)$ (\lk{section*.1240}{Lemma\nobreakspace 11.1.13\null \nobreakspace\textup{{\textup  {(i)}}\null }}).
Then $u^{-1}ft$ is the composite
\[
  \abs{K}\xrightarrow{\;r^{-1}t\;}\abs{R}
  \xrightarrow{\;t_0^{-1}r\;}\abs{K_0}
  \xrightarrow{\;u_0^{-1}ft_0\;}\abs{L_0}
  \xrightarrow{\;m^{-1}u_0\;}\abs{M}
  \xrightarrow{\;u^{-1}m\;}\abs{L}.
\]
Fix $\sigma\in K$.
Start with the subcomplex of $K$ formed by the faces of $\sigma$, and choose successively in $R$, $K_0$, $L_0$, $M$, and $L$ a finite subcomplex whose realization contains the image of the one chosen before it.
Each of the five maps restricts to a PL map of Euclidean polyhedra between the realizations of the chosen subcomplexes:
\begin{enumerate}[label=\textup{(\arabic*)}]
  \item the maps $t_0^{-1}r$, $u_0^{-1}ft_0$, and $u^{-1}m$ are affine on closed simplices;
  \item the map $r^{-1}t$ is affine on each of the finitely many nonempty compact convex cells $\Delta^\sigma\cap t^{-1}r(\Delta^\rho)$ ($\rho\in R$), which cover $\Delta^\sigma$ (\lk{proposition.A.11.5}{Proposition\nobreakspace A.11.5\null });
  \item for each simplex $\lambda$ of the subcomplex chosen in $L_0$, the map $m^{-1}u_0$ is affine on each of the finitely many nonempty compact convex cells $\Delta^\lambda\cap u_0^{-1}m(\Delta^\mu)$ ($\mu\in M$), which cover $\Delta^\lambda$.
\end{enumerate}
Hence the composite is a PL map of Euclidean polyhedra from $\Delta^\sigma$ into $\abs{L_\sigma}$ for the finite subcomplex $L_\sigma$ chosen in $L$ (\lk{proposition.A.11.20}{Proposition\nobreakspace A.11.20\null }).

Conversely, suppose the condition holds.
For every finite subcomplex $K_1\subseteq K$, the graph of $u^{-1}ft|_{\abs{K_1}}$ is the union of the graphs over the simplices of $K_1$, so $u^{-1}ft$ maps $K_1$ by a PL map of Euclidean polyhedra into the finite subcomplex $\bigcup_{\sigma\in K_1}L_\sigma$.
Every edge-path component $K_c$ of $K$ has countably many vertices, since each vertex has finitely many neighbours (\lk{definition.11.1.3}{Definition\nobreakspace 11.1.3\null }), and $\abs{K_c}$ is open, closed, and connected, so $u^{-1}ft(\abs{K_c})\subseteq\abs{L_c}$ for a component $L_c$ of $L$.
Enumerating vertices embeds $\abs{K_c}$ and $\abs{L_c}$ as locally finite simplicial complexes in $\R^\infty$, whose weak topology restricts to the final topology because each $\R^n$ meets only finitely many of their closed simplices.
By \lk{proposition.A.11.19}{Proposition\nobreakspace A.11.19\null }, $K_c$ has a subdivision $K'_c$ on each simplex of which $u^{-1}ft$ is affine into a simplex of $L$.
Let $K'\in\SimpComp_{\lfin}$ be the disjoint union of the locally finite complexes $K'_c$, regarded abstractly, and let $t'\colon\abs{K'}\to X$ be $t$ composed with the inclusions of their simplices.
This continuous bijection is a homeomorphism on each member of the locally finite closed cover of $\abs{K'}$ by closed simplices (\lk{lemma.11.1.5}{Lemma\nobreakspace 11.1.5\null }), whose images form a locally finite closed cover of $X$ because each closed simplex of $K$ contains only finitely many of them, so it is a homeomorphism.
Thus $(K',t')$ is a triangulation refining $(K,t)$ as claimed, and $f$ is PL.
\end{proof}

\begin{lemma}[Triangulation of open subsets]
\label{lem:sp-open-subset-triangulation}
Let $K\in\SimpComp_{\lfin}$ and let $U\subseteq\abs{K}$ be open.
\begin{enumerate}[label=\textup{(\roman*)}]
  \item\ilb{item:sp-open-subset-triangulation-existence} There exists a triangulation $u\colon\abs{J}\xrightarrow{\cong}U$ with $J\in\SimpComp_{\lfin}$ such that, for each $\tau\in J$, the restriction $u|_{\Delta^\tau}$ is an affine embedding into $\Delta^\sigma$ for some $\sigma\in K$.
  \item\ilb{item:sp-open-subset-triangulation-uniqueness} For an open subset $U$ of a polyhedron $X$, every two triangulations of $U$ as in \lk{section*.1244}{\textup{{\textup  {(i)}}\null }} (with respect to triangulations of $X$) admit a common refinement.
\end{enumerate}
\end{lemma}
\begin{proof}[prf:sp-open-subset-triangulation]
For assertion~\lk{section*.1244}{\textup{{\textup  {(i)}}\null }}, apply \lk{proposition.A.11.18}{Proposition\nobreakspace A.11.18\null } to $U$ on each component of $\abs{K}$. Every component is open and has countably many simplices, since every vertex has finite degree and every vertex in its component is connected to it by a finite edge path. The resulting disjoint union triangulation is locally finite.

For assertion~\lk{section*.1245}{\textup{{\textup  {(ii)}}\null }}, refine the two ambient triangulations to a common one (\lk{section*.1240}{Lemma\nobreakspace 11.1.13\null \nobreakspace\textup{{\textup  {(i)}}\null }}).
Let $R$ be a closed simplex of this refinement, and let $A$ and $B$ be closed simplices of the first and second triangulations of $U$.
Both $R$ and $A$ are affinely embedded in closed simplices of the first ambient triangulation, so $R\cap A$ is empty or a compact convex cell in $R$ (\lk{proposition.A.11.5}{Proposition\nobreakspace A.11.5\null }), and the same holds for $R\cap B$ in the second.
The nonempty cells $R\cap A\cap B$ and their faces therefore form a locally finite complex of compact convex cells on $U$.
Its subdivision without new vertices under a total vertex order refines both triangulations of $U$ (\lk{proposition.A.11.13}{Proposition\nobreakspace A.11.13\null }).
\end{proof}

\begin{definition}[Induced PL structure on open subsets]
\label{def:sp-open-pl-structure}
Let $X$ be a polyhedron and let $U\subseteq X$ be open.
The \emph{induced PL structure} on $U$ is the equivalence class of the triangulations of \lk{lemma.11.1.15}{Lemma\nobreakspace 11.1.15\null }.
\end{definition}

For a second-countable polyhedron the triangulations form a family in the sense of \cite[{Definition~2.5.2, p.~38}]{Fri20}, by \lk{section*.1240}{Lemma\nobreakspace 11.1.13\null \nobreakspace\textup{{\textup  {(i)}}\null }}. We use the equivalent description by PL coordinate maps from \cite[{Theorem~B.3.7, p.~731}]{Fri20}.

\begin{lemma}[PL inverses and compact PL embeddings]
\label{lem:sp-pl-inverse-embeddings}
\leavevmode
\begin{enumerate}[label=\textup{(\roman*)}]
  \item\ilb{item:sp-pl-inverse-homeo} Every PL homeomorphism $f\colon X\to Y$ between polyhedra (\lk{definition.11.1.7}{Definition\nobreakspace 11.1.7\null }) has a PL inverse $f^{-1}\colon Y\to X$, hence is a PL isomorphism.
  \item\ilb{item:sp-pl-inverse-compact-embedding} For every compact polyhedron $C$, every polyhedron $X$, and every injective PL map $f\colon C\to X$, the image $f(C)$ is a closed subpolyhedron of $X$ and $f\colon C\xrightarrow{\cong}f(C)$ is a PL isomorphism.
\end{enumerate}
\end{lemma}
\begin{proof}[prf:sp-pl-inverse-embeddings]
\emph{Assertion~\lk{section*.1247}{\textup{{\textup  {(i)}}\null }}.}
Apply \lk{proposition.A.11.19}{Proposition\nobreakspace A.11.19\null } to $f$ on each component, where it is a proper homeomorphism. The resulting simplicial homeomorphisms are simplicial isomorphisms, and their inverses assemble to a PL inverse.

\emph{Assertion~\lk{section*.1248}{\textup{{\textup  {(ii)}}\null }}.}
Choose a finite triangulation $(K,t)$ of $C$ (\lk{lemma.11.1.12}{Lemma\nobreakspace 11.1.12\null }) and a triangulation $(L,u)$ of $X$ such that $u^{-1}ft$ maps every simplex of $K$ affinely into a simplex of $L$.
Because $C$ is compact and $X$ is Hausdorff, $f\colon C\to f(C)$ is a homeomorphism, and $f(C)$ meets only finitely many simplices of $L$ (\lk{lemma.11.1.5}{Lemma\nobreakspace 11.1.5\null }), hence lies in $u(\abs{L_1})$ for a finite subcomplex $L_1\subseteq L$.
Inside the finite geometric polyhedron $\abs{L_1}$, the set $u^{-1}(f(C))=\bigcup_{\sigma\in K}u^{-1}ft(\Delta^\sigma)$ is a finite union of affine simplices, hence a compact subpolyhedron (\lk{proposition.A.11.1}{Proposition\nobreakspace A.11.1\null }, \lk{proposition.A.11.4}{Proposition\nobreakspace A.11.4\null }).
By \lk{proposition.A.11.8}{Proposition\nobreakspace A.11.8\null }, $L_1$ admits a finite subdivision $L'_1$ containing $u^{-1}(f(C))$ as a subcomplex $L_0\subseteq L'_1$, which extends to a locally finite subdivision $L'$ of $L$ (\lk{section*.1240}{Lemma\nobreakspace 11.1.13\null \nobreakspace\textup{{\textup  {(i)}}\null }}).
Thus $f(C)=u(\abs{L_0})$ is a closed subpolyhedron of $X$.
Cutting each $\Delta^\sigma$ ($\sigma\in K$) by the affine preimages of the finitely many simplices of $L_0$ and subdividing without new vertices (\lk{proposition.A.11.5}{Proposition\nobreakspace A.11.5\null }, \lk{proposition.A.11.7}{Proposition\nobreakspace A.11.7\null }) shows that $f\colon C\to f(C)$ is a PL homeomorphism, hence a PL isomorphism by \lk{section*.1247}{\textup{{\textup  {(i)}}\null }}.
\end{proof}

\begin{definition}[Locally polyhedral subsets]
\label{def:sp-locally-polyhedral-subset}
Let $X$ be a polyhedron.
A \emph{locally polyhedral subset} of $X$ is a subset $A\subseteq X$ that is open in some closed subpolyhedron $Z\subseteq X$ (\lk{definition.11.1.6}{Definition\nobreakspace 11.1.6\null }).
\end{definition}

\begin{lemma}[Induced PL structure on locally polyhedral subsets]
\label{lem:sp-locally-polyhedral-well-defined}
Let $X$ be a polyhedron and let $A\subseteq X$ be open in two closed subpolyhedra $Z,Z'\subseteq X$ (\lk{definition.11.1.18}{Definition\nobreakspace 11.1.18\null }).
Equipping $Z$ and $Z'$ with their subcomplex PL structures, the induced open-subset PL structures on $A$ from $Z$ and from $Z'$ (\lk{definition.11.1.16}{Definition\nobreakspace 11.1.16\null }) coincide.
\end{lemma}
\begin{proof}[prf:sp-locally-polyhedral-well-defined]
Choose a common refinement $(K,t)$ of triangulations of $X$ in which $Z$ and $Z'$ are realizations of subcomplexes $K_Z,K_{Z'}\subseteq K$ (\lk{section*.1240}{Lemma\nobreakspace 11.1.13\null \nobreakspace\textup{{\textup  {(i)}}\null }}).
Then $Z\cap Z'=t(\abs{K_Z\cap K_{Z'}})$ is a closed subpolyhedron of $X$ containing $A$ as an open subset.
Every triangulation of $A$ constructed in $K_Z\cap K_{Z'}$ by \lk{lemma.11.1.15}{Lemma\nobreakspace 11.1.15\null } is simultaneously an affine-subsimplex triangulation of $A$ in $K_Z$ and in $K_{Z'}$.
Hence the induced PL structures on $A$ from $Z$ and $Z'$ coincide (\lk{section*.1245}{Lemma\nobreakspace 11.1.15\null \nobreakspace\textup{{\textup  {(ii)}}\null }}).
\end{proof}

\begin{definition}[Induced PL structure on locally polyhedral subsets]
\label{def:sp-locally-polyhedral-pl-structure}
Let $X$ be a polyhedron and let $A\subseteq X$ be a locally polyhedral subset (\lk{definition.11.1.18}{Definition\nobreakspace 11.1.18\null }).
The \emph{induced PL structure} on $A$ is the open-subset PL structure (\lk{definition.11.1.16}{Definition\nobreakspace 11.1.16\null }) inherited from a closed subpolyhedron $Z\subseteq X$ in which $A$ is open, which does not depend on $Z$ by \lk{lemma.11.1.19}{Lemma\nobreakspace 11.1.19\null }.
\end{definition}

\begin{lemma}[Product triangulations of polyhedra]
\label{lem:sp-product-pl-well-defined}
Let $X$ and $Y$ be polyhedra with triangulations $(K,t)$ and $(L,u)$.
The prisms $\Delta^\sigma\times\Delta^\tau$ ($\sigma\in K$, $\tau\in L$) form a locally finite complex of compact convex cells on $X\times Y$.
Subdividing these prisms without new vertices under a chosen total order on the product vertex set yields a locally finite triangulation of $X\times Y$ whose equivalence class does not depend on $(K,t)$, $(L,u)$, or the vertex order.
\end{lemma}
\begin{proof}[prf:sp-product-pl-well-defined]
\emph{Step~1: the subdivided prisms triangulate $X\times Y$.}
Each prism is a compact convex cell whose nonempty faces are the prisms $\Delta^{\sigma'}\times\Delta^{\tau'}$ with $\sigma'\subseteq\sigma$ and $\tau'\subseteq\tau$ (\lk{proposition.A.11.5}{Proposition\nobreakspace A.11.5\null }).
Two prisms that meet do so in the product of the intersections of their factors, which is a common face.
Since $K$ and $L$ are locally finite, each point of $X\times Y$ has a product neighbourhood meeting only finitely many prisms (\lk{lemma.11.1.5}{Lemma\nobreakspace 11.1.5\null }).
Hence the prisms form a locally finite complex of compact convex cells, which a total order on its vertices subdivides without new vertices (\lk{proposition.A.11.13}{Proposition\nobreakspace A.11.13\null }).
The resulting closed simplices form a locally finite cover of $X\times Y$ by compact sets, so the realization of this subdivision is homeomorphic to $X\times Y$.

\emph{Step~2: two such triangulations have a common refinement.}
For $i\in\{1,2\}$, let $P_i$ be a triangulation of $X\times Y$ obtained in this way from triangulations $(K_i,t_i)$ of $X$ and $(L_i,u_i)$ of $Y$.
Choose a common refinement $(M,v)$ of $(K_1,t_1)$ and $(K_2,t_2)$ and a common refinement $(N,w)$ of $(L_1,u_1)$ and $(L_2,u_2)$ (\lk{section*.1240}{Lemma\nobreakspace 11.1.13\null \nobreakspace\textup{{\textup  {(i)}}\null }}).
Every prism $C$ over $M$ and $N$ is affinely embedded in a prism over $K_i$ and $L_i$ for each $i$.
Hence, for all closed simplices $A_1$ of $P_1$ and $A_2$ of $P_2$, the intersection $C\cap A_1\cap A_2$ in $X\times Y$ is empty or a compact convex cell in $C$ (\lk{proposition.A.11.5}{Proposition\nobreakspace A.11.5\null }).
Each $C$ meets only finitely many closed simplices of $P_1$ and $P_2$ by compactness, and these cells agree on shared faces.
They form, with their faces, a locally finite complex of compact convex cells, whose subdivision without new vertices under a total vertex order refines $P_1$ and $P_2$ (\lk{proposition.A.11.13}{Proposition\nobreakspace A.11.13\null }).
\end{proof}

\begin{definition}[Product PL structures]
\label{def:sp-product-pl-structure}
For polyhedra $X$ and $Y$, the \emph{product PL structure} on $X\times Y$ is the equivalence class of triangulations of \lk{lemma.11.1.21}{Lemma\nobreakspace 11.1.21\null }.
\end{definition}

\begin{lemma}[Projections and products of PL maps]
\label{lem:sp-product-pl-maps}
Let $X,Y,X',Y'$ be polyhedra, and equip $X\times Y$ and $X'\times Y'$ with their product PL structures (\lk{definition.11.1.22}{Definition\nobreakspace 11.1.22\null }).
Then the coordinate projections $\pr_X\colon X\times Y\to X$ and $\pr_Y\colon X\times Y\to Y$ are PL, and for all PL maps $f\colon X\to X'$ and $g\colon Y\to Y'$, the product map $f\times g\colon X\times Y\to X'\times Y'$ is PL.
\end{lemma}
\begin{proof}[prf:sp-product-pl-maps]
In every vertex-ordered prism triangulation of $X\times Y$ (\lk{lemma.11.1.21}{Lemma\nobreakspace 11.1.21\null }), every simplex lies inside a prism $\Delta^\sigma\times\Delta^\tau$ on which $\pr_X$ and $\pr_Y$ are affine into $\Delta^\sigma$ and $\Delta^\tau$, so both projections are PL.
Given PL maps $f\colon X\to X'$ and $g\colon Y\to Y'$, choose triangulations $(K,t),(K',t')$ making $f$ simplexwise affine and $(L,u),(L',u')$ making $g$ simplexwise affine (\lk{definition.11.1.7}{Definition\nobreakspace 11.1.7\null }), and fix vertex-ordered prism triangulations $P$ of $X\times Y$ and $P'$ of $X'\times Y'$ (\lk{lemma.11.1.21}{Lemma\nobreakspace 11.1.21\null }).
Each prism $\Delta^\sigma\times\Delta^\tau$ ($\sigma\in K$, $\tau\in L$) maps affinely under $f\times g$ into a prism $\Delta^{\sigma'}\times\Delta^{\tau'}$ ($\sigma'\in K'$, $\tau'\in L'$), which is subdivided into finitely many simplices of $P'$.
Cutting each $\Delta^\sigma\times\Delta^\tau$ by the nonempty affine preimages of those finitely many simplices of $P'$ yields a locally finite complex of compact convex cells on $X\times Y$ agreeing on shared prism faces (\lk{proposition.A.11.5}{Proposition\nobreakspace A.11.5\null }).
Subdividing the intersections of this cell complex with the simplices of $P$ without new vertices under a global total vertex order (\lk{proposition.A.11.13}{Proposition\nobreakspace A.11.13\null }) gives a triangulation of $X\times Y$ refining $P$ on which $f\times g$ is simplexwise affine into $P'$.
Hence $f\times g$ is PL (\lk{definition.11.1.7}{Definition\nobreakspace 11.1.7\null }).
\end{proof}

\begin{lemma}[Preimages, corestrictions, diagonals, and pairings]
\label{lem:sp-pl-preimages}
Let $h\colon W\to Z'$ be a PL map of polyhedra (\lk{definition.11.1.7}{Definition\nobreakspace 11.1.7\null }) and let $Z\subseteq Z'$ be a closed subpolyhedron (\lk{definition.11.1.6}{Definition\nobreakspace 11.1.6\null }).
Then $h^{-1}(Z)$ is a closed subpolyhedron of $W$, and if $h(W)\subseteq Z$, then $h$ corestricts to a PL map $W\to Z$.
In particular, for every polyhedron $B$, the diagonal $\Delta_B\subseteq B\times B$ is a closed subpolyhedron, the diagonal map $\delta_B\colon B\to B\times B$ and every pairing $(f,g)\colon W\to X\times Y$ of PL maps are PL, and for PL maps $f\colon X\to B$ and $g\colon Y\to B$, $(f\times g)^{-1}(\Delta_B)$ is a closed subpolyhedron of $X\times Y$.
If $h(W)\subseteq U$ for an open subset $U\subseteq Z'$ with its induced PL structure (\lk{definition.11.1.16}{Definition\nobreakspace 11.1.16\null }), then $h$ corestricts to a PL map $W\to U$.
\end{lemma}
\begin{proof}[prf:sp-pl-preimages]
Choose a triangulation $(L,u)$ of $Z'$ with $Z=u(\abs{L_0})$ for a subcomplex $L_0\subseteq L$ (\lk{definition.11.1.6}{Definition\nobreakspace 11.1.6\null }), and a triangulation $(K,t)$ of $W$ on every simplex of which $u^{-1}ht$ is affine into a simplex of $L$ (\lk{lemma.11.1.14}{Lemma\nobreakspace 11.1.14\null }).
Let $\rho\in K$, mapped affinely into $\Delta^\lambda$ ($\lambda\in L$).
The preimage of a face of $\Delta^\lambda$ is the common zero set of finitely many nonnegative affine functions on $\Delta^\rho$, the barycentric coordinates outside that face, and hence is a face of $\Delta^\rho$ or empty.
Since $\abs{L_0}\cap\Delta^\lambda$ is a union of faces of $\Delta^\lambda$, it follows that $h^{-1}(Z)=t(\abs{K_0})$ for the subcomplex $K_0\subseteq K$ of simplices mapping into $Z$, a closed subpolyhedron of $W$.
If $h(W)\subseteq Z$, then $u^{-1}ht$ maps each $\Delta^\rho$ into the face of $\Delta^\lambda$ containing the image of the barycentre of $\Delta^\rho$ in its relative interior, which belongs to $L_0$; so $h\colon W\to Z$ is PL (\lk{definition.11.1.7}{Definition\nobreakspace 11.1.7\null }).

For a polyhedron $B$ with triangulation $(J,v)$, fix a total order on the vertices of $J$ and equip the product vertex set of the prism complex $\{\Delta^\sigma\times\Delta^\tau\}_{\sigma,\tau\in J}$ with the product lexicographic order, using the same vertex order on both factors.
Form the vertex-ordered prism triangulation of $B\times B$ (\lk{lemma.11.1.21}{Lemma\nobreakspace 11.1.21\null }, \lk{proposition.A.11.13}{Proposition\nobreakspace A.11.13\null }).
We show by induction on $\dim\sigma$ that, for every $\sigma=\{v_0<\cdots<v_k\}\in J$, the diagonal $k$-simplex $\Delta^\sigma_{\mathrm{diag}}=\operatorname{conv}\bigl((v_0,v_0),\ldots,(v_k,v_k)\bigr)\subseteq\Delta^\sigma\times\Delta^\sigma$ is a simplex of this triangulation.
For $k=0$, this is the vertex $(v_0,v_0)$.
For $k\geq1$, the least vertex of $\Delta^\sigma\times\Delta^\sigma$ is $(v_0,v_0)$, and the facet $F=\Delta^{\sigma\setminus\{v_0\}}\times\Delta^\sigma$ does not contain $(v_0,v_0)$ and contains $\Delta^{\sigma\setminus\{v_0\}}\times\Delta^{\sigma\setminus\{v_0\}}$ as a boundary face.
By the induction hypothesis, $\Delta^{\sigma\setminus\{v_0\}}_{\mathrm{diag}}$ is a simplex of the subdivision of $\Delta^{\sigma\setminus\{v_0\}}\times\Delta^{\sigma\setminus\{v_0\}}$, hence of $F$; coning $F$ from $(v_0,v_0)$ produces $\Delta^\sigma_{\mathrm{diag}}$.
Since every face of $\Delta^\sigma_{\mathrm{diag}}$ is $\Delta^\tau_{\mathrm{diag}}$ for a face $\tau\subseteq\sigma$, these diagonal simplices form a subcomplex realizing $\Delta_B$, so $\Delta_B$ is a closed subpolyhedron of $B\times B$.
Moreover, $\delta_B\colon B\to B\times B$ maps each $\Delta^\sigma$ affinely onto $\Delta^\sigma_{\mathrm{diag}}$ and is therefore PL (\lk{definition.11.1.7}{Definition\nobreakspace 11.1.7\null }).
Hence every pairing $(f,g)=(f\times g)\circ\delta_W\colon W\to X\times Y$ of PL maps is PL (\lk{lemma.11.1.23}{Lemma\nobreakspace 11.1.23\null }, \lk{section*.1241}{Lemma\nobreakspace 11.1.13\null \nobreakspace\textup{{\textup  {(ii)}}\null }}).
Because $f\times g\colon X\times Y\to B\times B$ is PL (\lk{lemma.11.1.23}{Lemma\nobreakspace 11.1.23\null }), the first assertion implies that $(f\times g)^{-1}(\Delta_B)$ is a closed subpolyhedron of $X\times Y$.

Finally, let $U\subseteq Z'$ be open with $h(W)\subseteq U$.
The inclusion $U\to Z'$ is PL (\lk{definition.11.1.16}{Definition\nobreakspace 11.1.16\null }), so the graph $\{(w,h(w)):w\in W\}\subseteq W\times U$, the preimage of $\Delta_{Z'}$, is a closed subpolyhedron.
Its projection to $W$ is a PL homeomorphism and has a PL inverse (\lk{section*.1247}{Lemma\nobreakspace 11.1.17\null \nobreakspace\textup{{\textup  {(i)}}\null }}).
Composing this inverse with the projection to $U$ gives the PL map $h\colon W\to U$.
\end{proof}

\begin{definition}[Polyhedral fibre products]
\label{def:sp-polyhedral-fibre-product}
For PL maps $f\colon X\to B$ and $g\colon Y\to B$ of polyhedra, the \emph{polyhedral fibre product} $X\times_B Y$ is the closed subpolyhedron $(f\times g)^{-1}(\Delta_B)\subseteq X\times Y$ (\lk{lemma.11.1.24}{Lemma\nobreakspace 11.1.24\null }).
\end{definition}

\begin{convention}[Augmented faces]
\label{conv:sp-augmented-faces}
In joins, links, and cones, every simplicial complex is augmented by the empty face $\varnothing$, with $\dim\varnothing=-1$.
\end{convention}

\begin{definition}[Joins and simplex links]
\label{def:joins-simplex-links}
Use \lk{convention.11.1.26}{Convention\nobreakspace 11.1.26\null }.
For simplicial complexes $K$ and $L$ on disjoint vertex sets, the \emph{join} $K*L$ is the simplicial complex with augmented faces $\sigma\cup\tau$ ($\sigma\in K$, $\tau\in L$); write $\abs{K}*\abs{L}=\abs{K*L}$.
For a nonempty simplex $\sigma\in K$, its \emph{link} is $\Link_\sigma K=\{\tau\in K:\tau\cap\sigma=\varnothing,\ \tau\cup\sigma\in K\}$.
\end{definition}

\begin{definition}[Homogeneous cones]
\label{def:homogeneous-cones}
For a finite simplicial complex $K$ with vertex set $S$, its \emph{homogeneous cone} and \emph{radial function} are
\[
  \Cone(K)=\{(t_s)_{s\in S}\in\R_{\geq0}^S:\supp(t)\in K\},
  \qquad
  \rho_K(t)=\sum_{s\in S}t_s.
\]
Here $\supp(0)=\varnothing$ is the augmented empty face (\lk{convention.11.1.26}{Convention\nobreakspace 11.1.26\null }).
Define the \emph{unit closed cone} $\Cone_{\leq1}(K)=\{t\in\Cone(K):\rho_K(t)\leq1\}$ and, for every $\varepsilon>0$, the \emph{open truncated cone} $\Cone_{<\varepsilon}(K)=\{t\in\Cone(K):\rho_K(t)<\varepsilon\}$.
\end{definition}

\begin{notation}[Radial frusta and annuli]
\label{not:sp-radial-frusta}
For a finite simplicial complex $K$ with vertex set $S$, real numbers $0<\alpha<\beta$, and a nonempty simplex $\sigma\in K$, define the \emph{radial frustum} and the \emph{radial annulus}
\[
  F_\sigma(\alpha,\beta)=\{t\in\R_{\geq0}^S:\supp(t)\subseteq\sigma,\ \alpha\leq\rho_K(t)\leq\beta\},
  \qquad
  F_K(\alpha,\beta)=\bigcup_{\varnothing\neq\sigma\in K}F_\sigma(\alpha,\beta).
\]
\end{notation}

\begin{lemma}[Unit cones and radial frusta]
\label{lem:conpl-radial-frusta}
Let $K$ be a finite simplicial complex with vertex set $S$.
\begin{enumerate}[label=\textup{(\roman*)}]
  \item\ilb{item:conpl-radial-frusta-unit} One has $\Cone(\varnothing)=\{0\}$ and $\abs{K}=\{\rho_K=1\}\subseteq\Cone(K)$.
  Let $0\notin S$ be a new vertex.
  The affine map sending $0\mapsto0$ and each vertex $s\in S$ to the standard basis vector $e_s\in\R^S$ is a homeomorphism $\abs{\{0\}*K}\xrightarrow{\cong}\Cone_{\leq1}(K)$.
  \item\ilb{item:conpl-radial-frusta-complex} For all $0<\alpha<\beta$ and every nonempty $\sigma\in K$, the radial frustum $F_\sigma(\alpha,\beta)$ (\lk{notation.11.1.29}{Notation\nobreakspace 11.1.29\null }) is a compact convex polyhedral cell, and the frusta $F_\sigma(\alpha,\beta)$ ($\sigma\in K$ nonempty) with their faces form a finite cell complex in $\R^S$.
  \item\ilb{item:conpl-radial-frusta-triangulation} Triangulate $\Cone_{\leq1}(K)$ by $\{0\}*K$, and for every $m\geq1$ triangulate the radial annulus $F_K(2^{m-1},2^m)$ by a simplicial subdivision of its frusta without new vertices.
  These triangulations together form a locally finite triangulation of $\Cone(K)$, and the triangulations of $\Cone(K)$ obtained from two choices of the subdivisions have a common refinement.
\end{enumerate}
\end{lemma}
\begin{proof}[prf:conpl-radial-frusta]
\emph{Assertion~\lk{section*.1254}{\textup{{\textup  {(i)}}\null }}.}
When $K=\varnothing$, the only augmented face is $\varnothing$, so $\Cone(\varnothing)=\{0\}$.
The equality $\abs{K}=\{\rho_K=1\}\subseteq\Cone(K)$ follows from \lk{construction.11.1.4}{Construction\nobreakspace 11.1.4\null } and \lk{definition.11.1.28}{Definition\nobreakspace 11.1.28\null }.
Sending $(t_0,(t_s)_{s\in S})\in\abs{\{0\}*K}$ to $(t_s)_{s\in S}\in\Cone_{\leq1}(K)$ is a continuous bijection between compact Hausdorff spaces with inverse $t\mapsto(1-\rho_K(t),t)$.

\emph{Assertion~\lk{section*.1255}{\textup{{\textup  {(ii)}}\null }}.}
The frustum $F_\sigma(\alpha,\beta)$ is cut out of $\R^S$ by the affine conditions $t_s=0$ ($s\notin\sigma$), $t_s\geq0$ ($s\in\sigma$), $\rho_K\geq\alpha$, and $\rho_K\leq\beta$, and it is bounded, so it is a compact convex polyhedral cell (\lk{proposition.A.11.5}{Proposition\nobreakspace A.11.5\null }).
Each of its nonempty faces is obtained by turning some of these inequalities into equalities, so it is a frustum over a nonempty face of $\sigma$ or an end $\{\rho_K=\alpha\}$ or $\{\rho_K=\beta\}$ of such a frustum.
The frusta over two nonempty simplices $\sigma,\tau\in K$ are disjoint if $\sigma\cap\tau=\varnothing$, and otherwise meet in their common face $F_{\sigma\cap\tau}(\alpha,\beta)$.

\emph{Assertion~\lk{section*.1256}{\textup{{\textup  {(iii)}}\null }}.}
The ends of $F_\sigma(2^{m-1},2^m)$ are the simplices $2^{m-1}\Delta^\sigma$ and $2^m\Delta^\sigma$, which a subdivision without new vertices leaves unsubdivided.
Hence two consecutive pieces induce the same triangulation of their common level $\{\rho_K=2^{m-1}\}=2^{m-1}\abs{K}$, with simplices $2^{m-1}\Delta^\sigma$.
Each open set $\{\rho_K<2^m\}$ meets only finitely many pieces, and these sets cover $\Cone(K)$.
The closed simplices of all pieces therefore form a locally finite closed cover of $\Cone(K)$ by compact sets, and they triangulate it.

For two choices of the subdivisions, the nonempty intersections of closed simplices of the two subdivisions of one annulus form, with their faces, a finite complex of compact convex cells (\lk{proposition.A.11.5}{Proposition\nobreakspace A.11.5\null }) in which the simplices of both end levels are unsubdivided.
Subdividing it without new vertices (\lk{proposition.A.11.7}{Proposition\nobreakspace A.11.7\null }) gives a common refinement on every annulus that leaves both end levels unsubdivided.
Together with $\{0\}*K$, these form a common refinement of the two triangulations of $\Cone(K)$.
\end{proof}

\begin{construction}[The PL structure on a cone]
\label{con:sp-cone-pl-structure}
For a finite simplicial complex $K$, decompose its homogeneous cone as
\[
  \Cone(K)=\Cone_{\leq1}(K)\cup\bigcup_{m\geq1}F_K(2^{m-1},2^m).
\]
Triangulate $\Cone_{\leq1}(K)$ by $\{0\}*K$ (\lk{section*.1254}{Lemma\nobreakspace 11.1.30\null \nobreakspace\textup{{\textup  {(i)}}\null }}) and each dyadic annulus $F_K(2^{m-1},2^m)$ ($m\geq1$) by a simplicial subdivision of its frusta without new vertices (\lk{section*.1255}{Lemma\nobreakspace 11.1.30\null \nobreakspace\textup{{\textup  {(ii)}}\null }}, \lk{proposition.A.11.7}{Proposition\nobreakspace A.11.7\null }).
Give $\Cone(K)$ the PL structure of the resulting locally finite triangulation, which does not depend on the subdivisions by \lk{section*.1256}{Lemma\nobreakspace 11.1.30\null \nobreakspace\textup{{\textup  {(iii)}}\null }}.
For every $\varepsilon>0$, give $\Cone_{<\varepsilon}(K)$ its induced open-subset PL structure (\lk{definition.11.1.16}{Definition\nobreakspace 11.1.16\null }).
\end{construction}

\begin{notation}[Truncated external and directed masses]
\label{not:sp-truncated-masses}
Here \emph{mass} refers to the coordinate sum of a nonnegative vector, and in particular to the truncation threshold $h\in[0,1]$, and the parameter simplices carry their usual coordinates (\lk{construction.11.1.4}{Construction\nobreakspace 11.1.4\null }).
For $p\geq0$, $q=(q_0,\ldots,q_p)\in\Delta^p$, and $h\in[0,1]$, define the cumulative tail sums and the \emph{truncated external mass} $\Trunc_h(q)=(\Trunc_h(q)_0,\ldots,\Trunc_h(q)_p)\in\R^{p+1}$ by
\begin{equations*}[c]
  Q_j=\sum_{a=j}^p q_a\quad(0\leq j\leq p),
  \qquad Q_{p+1}=0,\\
  \Trunc_h(q)_j=\min(Q_j,h)-\min(Q_{j+1},h)\quad(0\leq j\leq p).
\end{equations*}
For $0<h\leq1$, put
\[
  \samp_h(q)=\frac{\Trunc_h(q)}{h}.
\]
Write a point $(t_0,\ldots,t_k)\in\Delta^k$ in cumulative coordinates $T_i=\sum_{a=i}^k t_a$ for $1\leq i\leq k$. Define the \emph{truncated directed mass} $\Trunc_h(T)=(\Trunc_h(T)_1,\ldots,\Trunc_h(T)_k)\in\R^k$ by
\[
  \Trunc_h(T)_i=\min(T_i,h)\qquad(1\leq i\leq k).
\]
\end{notation}

\begin{lemma}[Mass identities]
\label{lem:sp-mass-identities}
In the notation of \lk{notation.11.1.32}{Notation\nobreakspace 11.1.32\null }, let $\alpha\colon[\ell]\to[p]$ be monotone and write $\abs{\alpha}\colon\R^{\ell+1}\to\R^{p+1}$ for the linear block-sum map $(\abs{\alpha}v)_j=\sum_{\alpha(r)=j}v_r$.
For all $q\in\Delta^p$, $z\in\Delta^\ell$, cumulative $T\in\Delta^k$, $0\leq j\leq p$, and $0\leq b\leq h\leq1$:
\begin{enumerate}[label=\textup{(\roman*)}]
  \item\ilb{item:sp-mass-identities-homogeneity-simplex-rescaling} if $h>0$, then $h\,\Trunc_{b/h}\bigl(\samp_h(q)\bigr)=\Trunc_b(q)$;
  \item\ilb{item:sp-mass-identities-naturality-ordinal-maps} $\abs{\alpha}\Trunc_h(z)=\Trunc_h(\abs{\alpha}z)$;
  \item\ilb{item:sp-mass-identities-rescaling-fixes-simplex-vertices} $\Trunc_h(e_j)=he_j$, so $\samp_h(e_j)=e_j$ whenever $h>0$;
  \item\ilb{item:sp-mass-identities-composition-cumulative-rescaling} if $h>0$, then for every $1\leq i\leq k$, $h\,\Trunc_{b/h}\bigl(\Trunc_h(T)/h\bigr)_i=\Trunc_b(T)_i$;
  \item\ilb{item:sp-mass-identities-nonnegativity-normalization-rescaled-masses} $0\leq\Trunc_h(q)_j\leq q_j$ and $\sum_{j=0}^p\Trunc_h(q)_j=h$; if $h>0$, then $\samp_h(q)\in\Delta^p$ and $\Trunc_h(T)/h\in\Delta^k$.
\end{enumerate}
\end{lemma}
\begin{proof}[prf:sp-mass-identities]
Telescoping gives $\sum_{a=j}^p\Trunc_h(q)_a=\min(Q_j,h)$ for every $0\leq j\leq p$.
When $h>0$ and $0\leq b\leq h$, the $j$th upper tail sum of $\samp_h(q)$ is $\min(Q_j,h)/h$, so the $j$th coordinate of $h\,\Trunc_{b/h}(\samp_h(q))$ is
\[
  h\Bigl(\min\bigl\{\min(Q_j,h)/h,\,b/h\bigr\}-\min\bigl\{\min(Q_{j+1},h)/h,\,b/h\bigr\}\Bigr)
  =\min(Q_j,b)-\min(Q_{j+1},b)=\Trunc_b(q)_j.
\]
This proves~\lk{section*.1258}{\textup{{\textup  {(i)}}\null }}.
Put $Z_a=\sum_{c=a}^\ell z_c$ ($0\leq a\leq\ell$).
For monotone $\alpha$, the set $\{r\in[\ell]:\alpha(r)\geq j\}$ is either empty or an upper interval $\{m_j,\ldots,\ell\}$.
In the first case both upper tail sums vanish.
In the second case $(\abs{\alpha}z)_{\geq j}=Z_{m_j}$, so both upper tail sums equal $\min(Z_{m_j},h)$.
This proves~\lk{section*.1259}{\textup{{\textup  {(ii)}}\null }}.
Setting $\ell=0$ and $\alpha(0)=j$ yields~\lk{section*.1260}{\textup{{\textup  {(iii)}}\null }}, and $h\,\Trunc_{b/h}(\Trunc_h(T)/h)_i=\min(\min(T_i,h),b)=\Trunc_b(T)_i$ gives~\lk{section*.1261}{\textup{{\textup  {(iv)}}\null }}.
Since $w\mapsto\min(w,h)$ is nondecreasing and $1$-Lipschitz, $0\leq\Trunc_h(q)_j\leq Q_j-Q_{j+1}=q_j$. Also $\sum_{j=0}^p\Trunc_h(q)_j=\min(Q_0,h)-\min(Q_{p+1},h)=h$.
Hence $\samp_h(q)\in\Delta^p$ for $h>0$.
Since $1\geq T_1\geq\cdots\geq T_k\geq0$, we have $1\geq\Trunc_h(T)_1/h\geq\cdots\geq\Trunc_h(T)_k/h\geq0$, so $\Trunc_h(T)/h\in\Delta^k$.
This proves~\lk{section*.1262}{\textup{{\textup  {(v)}}\null }}.
\end{proof}

\begin{convention}[Balls, spheres, and PL manifolds]
\label{conv:balls-spheres}
For every $n\geq0$, an \emph{$n$-ball} is a polyhedron PL isomorphic to $\Delta^n$ and an \emph{$n$-sphere} is a polyhedron PL isomorphic to $\partial\Delta^{n+1}$; the $(-1)$-sphere is $S^{-1}=\varnothing$.
For $d\geq0$, a \emph{PL $d$-manifold with boundary} is a polyhedron locally PL isomorphic to open subsets of $\R^d$ or, when $d\geq1$, of $\R^{d-1}\times[0,\infty)$; it is \emph{boundaryless} when the model $\R^d$ suffices at every point.
\end{convention}

\begin{definition}[Point links]
\label{def:sp-point-link}
Let $X$ be a polyhedron and let $x\in X$.
A \emph{point link} of $x$ in $X$ is the polyhedron $\abs{\Link_{t^{-1}(x)}K}$ (\lk{definition.11.1.27}{Definition\nobreakspace 11.1.27\null }) for a triangulation $(K,t)$ of $X$ having $t^{-1}(x)$ as a vertex.
\end{definition}

\begin{definition}[Linear cells]
\label{def:sp-linear-cell}
For $d\geq0$, a \emph{linear $d$-cell} is a nonempty compact convex polyhedron in some $\R^N$ of affine dimension $d$.
\end{definition}

\begin{corollary}[Frontiers of linear cells are spheres]
\label{cor:sp-cell-frontier-sphere}
For every $d\geq0$, the boundary of a PL $d$-ball is a PL $(d-1)$-sphere; in particular, the frontier of every linear $d$-cell is a PL $(d-1)$-sphere.
\end{corollary}
\begin{proof}[prf:sp-cell-frontier-sphere]
By \lk{proposition.A.11.16}{Proposition\nobreakspace A.11.16\null }, the manifold boundary of the linear cell $\Delta^d$ is its frontier $\partial\Delta^d$, a PL $(d-1)$-sphere (\lk{convention.11.1.34}{Convention\nobreakspace 11.1.34\null }).
A PL homeomorphism from a PL $d$-ball onto $\Delta^d$ restricts to a PL homeomorphism between the manifold boundaries (\lk{proposition.A.11.15}{Proposition\nobreakspace A.11.15\null }, \lk{proposition.A.11.14}{Proposition\nobreakspace A.11.14\null }), so the boundary of the ball is a PL $(d-1)$-sphere.
The frontier of a linear $d$-cell is the boundary of a PL $d$-ball by \lk{proposition.A.11.16}{Proposition\nobreakspace A.11.16\null }.
\end{proof}

\begin{lemma}[Open-cover locality and finite closed-cover gluing of PL maps]
\label{lem:escfam-pl-gluing}
Let $X$ and $Y$ be polyhedra (\lk{definition.11.1.6}{Definition\nobreakspace 11.1.6\null }), and let $f\colon X\to Y$ be a continuous map.
\begin{enumerate}[label=\textup{(\roman*)}]
  \item\ilb{item:escfam-pl-gluing-open} If $\{U_\alpha\}$ is an open cover of $X$ such that, for every $\alpha$, the restriction $f|_{U_\alpha}\colon U_\alpha\to Y$ is PL for the induced PL structure on $U_\alpha$ (\lk{definition.11.1.16}{Definition\nobreakspace 11.1.16\null }, \lk{definition.11.1.7}{Definition\nobreakspace 11.1.7\null }), then $f$ is PL.
  \item\ilb{item:escfam-pl-gluing-closed} If $X=K_1\cup\cdots\cup K_m$ ($m\geq1$) for closed subpolyhedra $K_1,\ldots,K_m\subseteq X$ such that, for every $1\leq r\leq m$, the restriction $f|_{K_r}\colon K_r\to Y$ is PL, then $f$ is PL.
\end{enumerate}
\end{lemma}
\begin{proof}[prf:escfam-pl-gluing]
Fix a triangulation $(L,u)$ of $Y$.
By \lk{lemma.11.1.14}{Lemma\nobreakspace 11.1.14\null }, it suffices to cover each closed simplex $\Delta^\sigma$ of a triangulation $(S,t)$ of $X$ by finitely many compact convex cells on each of which $u^{-1}ft$ is a PL map of Euclidean polyhedra into a finite subcomplex of $L$: the graph over $\Delta^\sigma$ is then the union of the graphs over the cells.

\emph{Assertion~\lk{section*.1266}{\textup{{\textup  {(ii)}}\null }}.}
For each $1\leq r\leq m$, choose a triangulation of $X$ containing $K_r$ as a subcomplex (\lk{definition.11.1.6}{Definition\nobreakspace 11.1.6\null }), and by iterating \lk{section*.1240}{Lemma\nobreakspace 11.1.13\null \nobreakspace\textup{{\textup  {(i)}}\null }}, choose a common locally finite refinement $(S,t)$ of these $m$ triangulations.
Then, for every $1\leq r\leq m$, the simplices of $S$ mapping into $K_r$ form a subcomplex $S_r\subseteq S$ with $t(\abs{S_r})=K_r$.
Let $\sigma\in S$. The carrier of every point of $\Delta^\sigma$ lies in some $S_r$, so $\Delta^\sigma$ is the union of its faces $\Delta^\tau$ with $\tau$ in some $S_r$.
On such a face, $u^{-1}ft|_{\Delta^\tau}$ is a PL map of Euclidean polyhedra into a finite subcomplex of $L$, by \lk{lemma.11.1.14}{Lemma\nobreakspace 11.1.14\null } for the PL map $f|_{K_r}$ and the triangulations $(S_r,t|_{\abs{S_r}})$ and $(L,u)$.

\emph{Assertion~\lk{section*.1265}{\textup{{\textup  {(i)}}\null }}.}
Fix a triangulation $(S,t)$ of $X$ and $\sigma\in S$.
For each $\alpha$, choose a triangulation $(J_\alpha,v_\alpha)$ of $U_\alpha$ with respect to $(S,t)$ (\lk{section*.1244}{Lemma\nobreakspace 11.1.15\null \nobreakspace\textup{{\textup  {(i)}}\null }}, \lk{definition.11.1.16}{Definition\nobreakspace 11.1.16\null }).
By \lk{lemma.11.1.14}{Lemma\nobreakspace 11.1.14\null } for $f|_{U_\alpha}$, the map $u^{-1}fv_\alpha$ is a PL map of Euclidean polyhedra into a finite subcomplex of $L$ on every closed simplex $\Delta^\kappa$ of $J_\alpha$.
Since $t^{-1}v_\alpha$ embeds $\Delta^\kappa$ affinely into a simplex of $S$, the set $C_{\alpha,\kappa}=\Delta^\sigma\cap t^{-1}v_\alpha(\Delta^\kappa)$, when nonempty, is a compact convex cell (\lk{proposition.A.11.5}{Proposition\nobreakspace A.11.5\null }) on which $u^{-1}ft=(u^{-1}fv_\alpha)\circ(v_\alpha^{-1}t)$ is a PL map of Euclidean polyhedra (\lk{proposition.A.11.20}{Proposition\nobreakspace A.11.20\null }).
For $x\in\Delta^\sigma$, choose $\alpha$ with $t(x)\in U_\alpha$.
The closed simplices of $J_\alpha$ not containing $v_\alpha^{-1}t(x)$ have closed union (\lk{lemma.11.1.5}{Lemma\nobreakspace 11.1.5\null }), so the finitely many cells $C_{\alpha,\kappa}$ containing $x$ cover a neighbourhood of $x$ in $\Delta^\sigma$.
By compactness, finitely many cells $C_{\alpha,\kappa}$ cover $\Delta^\sigma$.
\end{proof}

\section{PL stratified spaces}\label{sec:sp-conical}

\subsection{Partitioned polyhedra and naive PL stratifications}\label{sec:naive-stratifications}

\begin{definition}[Partitioned polyhedra]
\label{def:conpl-partitioned-polyhedron}
A \emph{partitioned polyhedron} is a pair $(X,\mathcal P)$ consisting of a polyhedron $X$ (\lk{definition.11.1.6}{Definition\nobreakspace 11.1.6\null }) and a partition $\mathcal P$ of $X$ into nonempty subsets, called its \emph{pieces}.
A polyhedron $X$ written without an explicit partition is equipped with the trivial partition $\{X\}$ when $X\neq\varnothing$, and with $\varnothing$ when $X=\varnothing$.
A triangulation $(K,t)$ of $X$ is \emph{compatible with} $\mathcal P$ if, for every $\sigma\in K$, $t(\relint\Delta^\sigma)$ lies in a single piece of $\mathcal P$.
Given partitioned polyhedra $(X,\mathcal P)$ and $(Y,\mathcal Q)$, a \emph{piecewise isomorphism} $h\colon(X,\mathcal P)\xrightarrow{\cong}(Y,\mathcal Q)$ is a PL homeomorphism $h\colon X\xrightarrow{\cong}Y$ such that $\{h(S):S\in\mathcal P\}=\mathcal Q$.
\end{definition}

\begin{definition}[Restricted partitions and local components]
\label{def:conpl-local-component}
Let $(X,\mathcal P)$ be a partitioned polyhedron (\lk{definition.11.2.1}{Definition\nobreakspace 11.2.1\null }) and let $A\subseteq X$ be a locally polyhedral subset (\lk{definition.11.1.18}{Definition\nobreakspace 11.1.18\null }).
The \emph{restricted partition} $\mathcal P|_A$ of $A$ consists of the connected components of the nonempty intersections $A\cap S$ ($S\in\mathcal P$).
When $U\subseteq X$ is open, a \emph{local component} of $(X,\mathcal P)$ in $U$ is a piece of $\mathcal P|_U$, that is, a connected component of $S\cap U$ for some $S\in\mathcal P$.
\end{definition}

\begin{lemma}[Local components are invariant under open restriction]
\label{lem:conpl-local-components-restrict}
Let $(X,\mathcal P)$ be a partitioned polyhedron (\lk{definition.11.2.1}{Definition\nobreakspace 11.2.1\null }), and let $U\subseteq W\subseteq X$ be open subsets.
Then $(\mathcal P|_W)|_U=\mathcal P|_U$ (\lk{definition.11.2.2}{Definition\nobreakspace 11.2.2\null }).
\end{lemma}
\begin{proof}[prf:conpl-local-components-restrict]
Fix $S\in\mathcal P$.
Let $C$ be a connected component of $S\cap U$.
Because $C$ is a connected subset of $S\cap W$, it lies in a unique connected component $B$ of $S\cap W$.
Every connected subset of $B\cap U$ containing $C$ is a connected subset of $S\cap U$, hence equals $C$; thus $C$ is a connected component of $B\cap U$.
Conversely, let $B$ be a connected component of $S\cap W$ and let $C'$ be a connected component of $B\cap U$.
Then $C'$ lies in a connected component $C$ of $S\cap U$.
Since $C$ is a connected subset of $S\cap W$ meeting $B$, we have $C\subseteq B$, hence $C\subseteq B\cap U$ and $C'=C$.
Therefore $(\mathcal P|_W)|_U=\mathcal P|_U$.
\end{proof}

\begin{definition}[Coarsenings of a partition]
\label{def:conpl-coarsening}
Let $\mathcal P$ be a partition of a topological space $Y$, and let $\sim$ be an equivalence relation on $\mathcal P$.
The \emph{coarsening} $\mathcal P/{\sim}$ is the partition of $Y$ into the unions $\bigcup_{S\in c}S$ as $c$ ranges over the equivalence classes of $\sim$.
Its \emph{component refinement} $(\mathcal P/{\sim})^{\mathrm{cc}}$ is the partition of $Y$ into the connected components of the pieces of $\mathcal P/{\sim}$.
\end{definition}

\begin{definition}[Triangulated partitions]
\label{def:conpl-triangulated-partition}
A \emph{triangulated partition} is a partitioned polyhedron $(X,\mathcal X)$ (\lk{definition.11.2.1}{Definition\nobreakspace 11.2.1\null }) whose pieces are connected and which admits a triangulation of $X$ compatible with $\mathcal X$.
\end{definition}

\begin{definition}[Labelled polyhedra]
\label{def:conpl-labelled-polyhedron}
Let $X$ be a polyhedron and let $\Lambda$ be a set.
A function $\lambda\colon X\to\Lambda$ is a \emph{label map}; a triangulation $(K,t)$ of $X$ is \emph{compatible with} $\lambda$ if, for every $\sigma\in K$, $\lambda$ is constant on $t(\relint\Delta^\sigma)$.
A \emph{labelled polyhedron} $(X,\lambda)$ is a polyhedron with a label map admitting a triangulation compatible with $\lambda$.
Its \emph{label loci} are the nonempty sets $\lambda^{-1}(\alpha)$ ($\alpha\in\Lambda$), forming a partition of $X$.
Its \emph{component partition} is the restricted partition on $X$ (\lk{definition.11.2.2}{Definition\nobreakspace 11.2.2\null }), consisting of the connected components of its label loci.
\end{definition}

\begin{definition}[Distinguished closed subpolyhedra]
\label{def:conpl-distinguished-subpolyhedra}
A \emph{labelled polyhedron with distinguished closed subpolyhedra} is a triple $(X,\lambda,(A_i)_{i\in I})$ consisting of a labelled polyhedron $(X,\lambda)$ (\lk{definition.11.2.6}{Definition\nobreakspace 11.2.6\null }) and a finite family $(A_i)_{i\in I}$ of closed subpolyhedra of $X$ (\lk{definition.11.1.6}{Definition\nobreakspace 11.1.6\null }).
A triangulation $(K,t)$ of $X$ is \emph{compatible with} $(X,\lambda,(A_i)_{i\in I})$ if it is compatible with $\lambda$ and each $A_i$ is the realization of a subcomplex of $K$.
\end{definition}

\begin{definition}[Maps of labelled polyhedra]
\label{def:conpl-labelled-maps}
Let $(X,\lambda,(A_i)_{i\in I})$ and $(X',\lambda',(A'_i)_{i\in I})$ be labelled polyhedra with label maps into the same set $\Lambda$ and distinguished families indexed by the same finite set $I$ (\lk{definition.11.2.7}{Definition\nobreakspace 11.2.7\null }).
A PL map $h\colon X\to X'$ \emph{preserves labels} if $\lambda'\circ h=\lambda$, and \emph{preserves distinguished subpolyhedra} if $h(A_i)=A'_i$ for every $i\in I$.
\end{definition}

\begin{definition}[Labelled polyhedral germs]
\label{def:conpl-labelled-germ}
Two labelled polyhedra $(U,\lambda_U,(A_i)_{i\in I})$ and $(U',\lambda_{U'},(A'_i)_{i\in I})$ containing a point $x$ define the same \emph{labelled polyhedral germ} at $x$ if there exists an open neighbourhood $W$ of $x$ in both on which their PL structures, label maps, and distinguished subpolyhedra coincide.
\end{definition}

\begin{definition}[Topological stratifications]
\label{def:topological-stratification}
A \emph{topological stratification} of a Hausdorff space $X$ is a surjection $s\colon X\to Q$ onto a poset whose fibres $X_q=s^{-1}(q)$, called the \emph{strata}, satisfy the following conditions:
\begin{enumerate}[label=\textup{(\roman*)}]
  \item\ilb{item:topological-stratification-connected} each stratum $X_q$ is connected and locally closed in $X$;
  \item\ilb{item:topological-stratification-locally-finite} every point of $X$ has a neighbourhood meeting only finitely many strata;
  \item\ilb{item:topological-stratification-frontier} for all $q,r\in Q$,
  \[
    X_q\cap\overline{X_r}\neq\varnothing
    \quad\Longleftrightarrow\quad q\leq r
    \quad\Longleftrightarrow\quad X_q\subseteq\overline{X_r}.
  \]
\end{enumerate}
The poset $Q$ is the \emph{frontier poset}.
\end{definition}

\begin{definition}[Naive PL stratified spaces]
\label{def:naive-pl-stratification}
Let $s_X\colon X\to Q$ be a topological stratification (\lk{definition.11.2.10}{Definition\nobreakspace 11.2.10\null }) of a polyhedron $X$.
A triangulation $(K,t)$ of $X$ is \emph{compatible with} $s_X$ if $t^{-1}s_X^{-1}(D)$ is the realization of a subcomplex of $K$ for every downward-closed subset $D\subseteq Q$.
A \emph{naive PL stratified space} is a topological stratification $s_X\colon X\to Q$ of a polyhedron that admits a triangulation compatible with $s_X$.
Morphisms $(X\xrightarrow{s_X}Q)\to(Y\xrightarrow{s_Y}R)$ are pairs $(f,\phi)$ with $f$ PL and $\phi$ monotone making the square
\[
  \dg{144}{73.95586pt}{29.69003pt}{29.56839pt}
\]
commute, forming the category $\plStrat$.
\end{definition}

\begin{lemma}[Compatibility is constancy on open simplices]
\label{lem:conpl-compatibility-criterion}
Let $s\colon X\to Q$ be a topological stratification (\lk{definition.11.2.10}{Definition\nobreakspace 11.2.10\null }) of a polyhedron $X$, and let $(K,t)$ be a triangulation of $X$ (\lk{definition.11.1.6}{Definition\nobreakspace 11.1.6\null }).
Then $(K,t)$ is compatible with $s$ (\lk{definition.11.2.11}{Definition\nobreakspace 11.2.11\null }) if and only if, for every $\sigma\in K$, $s\circ t$ takes a constant value $\ell(\sigma)\in Q$ on $\relint\Delta^\sigma$ (that is, $(K,t)$ is compatible with the partition $\{X_q\}_{q\in Q}$ of \lk{definition.11.2.1}{Definition\nobreakspace 11.2.1\null }).
In that case, the map $\ell\colon\Face(K)\to Q$ is monotone.
\end{lemma}
\begin{proof}[prf:conpl-compatibility-criterion]
If $(K,t)$ is compatible with $s$, then for every $q\in Q$ the sets $(s\circ t)^{-1}(Q_{\leq q})$ and $(s\circ t)^{-1}(Q_{<q})$ are realizations of subcomplexes of $K$.
Since each subcomplex contains either all or none of every $\relint\Delta^\sigma$, the difference $(s\circ t)^{-1}(q)$ is a union of relative simplex interiors, so $s\circ t$ is constant on every $\relint\Delta^\sigma$.
Conversely, suppose that, for every $\sigma\in K$, $s\circ t$ takes a constant value $\ell(\sigma)$ on $\relint\Delta^\sigma$.
Let $\tau\subseteq\sigma$ in $K$.
Then $\relint\Delta^\tau\subseteq\Delta^\sigma=\overline{\relint\Delta^\sigma}$, so $t(\relint\Delta^\tau)\subseteq X_{\ell(\tau)}\cap\overline{X_{\ell(\sigma)}}$.
By \lk{section*.1271}{Definition\nobreakspace 11.2.10\null \nobreakspace\textup{{\textup  {(iii)}}\null }}, $\ell(\tau)\leq\ell(\sigma)$, so $\ell$ is monotone.
For every downward-closed subset $D\subseteq Q$, the simplices $\sigma\in K$ with $\ell(\sigma)\in D$ form a subcomplex realizing $(s\circ t)^{-1}(D)$.
Hence $(K,t)$ is compatible with $s$.
\end{proof}

\begin{lemma}[Supports of interior points of simplices in an orthant]
\label{lem:conpl-orthant-supports}
For every finite set $I$, every integer $k\geq0$, and every affine simplex $D=\operatorname{conv}(v_0,\ldots,v_k)\subseteq\R_{\geq0}^I$, every $p\in\relint D$ satisfies
\[
  \supp(p)=\bigcup_{i=0}^k\supp(v_i).
\]
\end{lemma}
\begin{proof}[prf:conpl-orthant-supports]
Every $p\in\relint D$ has the form $p=\sum_{i=0}^k\lambda_i v_i$ for scalars $\lambda_0,\ldots,\lambda_k>0$ with $\sum_{i=0}^k\lambda_i=1$.
Since every coordinate of each $v_i$ is nonnegative, for every $j\in I$ we have $p_j>0$ if and only if there exists $0\leq i\leq k$ with $(v_i)_j>0$.
Hence $\supp(p)=\bigcup_{i=0}^k\supp(v_i)$.
\end{proof}

\begin{definition}[Induced stratifications on locally polyhedral subsets]
\label{def:induced-open-restriction}
Let $(X\xrightarrow{s}Q)\in\plStrat$ (\lk{definition.11.2.11}{Definition\nobreakspace 11.2.11\null }) and let $A\subseteq X$ be a locally polyhedral subset (\lk{definition.11.1.18}{Definition\nobreakspace 11.1.18\null }).
Let $Q_A$ be the restricted partition of $A$ (\lk{definition.11.2.2}{Definition\nobreakspace 11.2.2\null }), equipped with the relation $C\leq C'$ if and only if $C\subseteq\overline{C'}$, and let $s_A\colon A\to Q_A$ send each $a\in A$ to the piece containing it.
When this relation is a partial order making $s_A\colon A\to Q_A$ a naive PL stratification of $A$ with its induced PL structure (\lk{definition.11.1.20}{Definition\nobreakspace 11.1.20\null }), write $X|_A=(A\xrightarrow{s_A}Q_A)$.
\end{definition}

\begin{definition}[Product and cone partitions]
\label{def:sp-partitioned-cones}
The \emph{product partition} on a product $X\times Y$ of partitioned polyhedra (\lk{definition.11.2.1}{Definition\nobreakspace 11.2.1\null }, \lk{definition.11.1.22}{Definition\nobreakspace 11.1.22\null }) consists of the products $S\times T$ of pieces $S$ of $X$ and $T$ of $Y$.
If $Q_X$ and $Q_Y$ are frontier posets of $X$ and $Y$, the \emph{product frontier poset} is $Q_X\times Q_Y$ with the componentwise order.
Let $L$ be a compact partitioned polyhedron with pieces $\{L_q\}$ and a finite triangulation $(K,\theta)$ with radial function $\rho_K$ (\lk{definition.11.1.28}{Definition\nobreakspace 11.1.28\null }).
For every interval $I\subseteq(0,\infty)$ and every piece $L_q$, set
\[
  I L_q=\bigl\{t\in\Cone(K)\setminus\{0\}:\rho_K(t)\in I,\ \theta\bigl(t/\rho_K(t)\bigr)\in L_q\bigr\}.
\]
When $\theta$ is omitted from the notation, $L$ is identified with $\abs{K}$ along $\theta$.
The \emph{cone partition} of $\Cone(K)$ has pieces $\{0\}$ and $(0,\infty)L_q$; for $\varepsilon>0$, the \emph{cone partition} of $\Cone_{<\varepsilon}(K)$ has pieces $\{0\}$ and $(0,\varepsilon)L_q$; and the \emph{cone partition} of $\Cone_{\leq1}(K)$ has pieces $\{0\}$ and $(0,1]L_q$.
\end{definition}

\begin{lemma}[Invariance of homogeneous cones]
\label{lem:conpl-cone-invariance}
Let $L$ be a compact polyhedron with finite triangulations $(K,\theta)$ and $(K',\theta')$ such that $(K',\theta')$ refines $(K,\theta)$ (\lk{definition.11.1.6}{Definition\nobreakspace 11.1.6\null }).
Then the map
\[
  c\colon\Cone(K')\longrightarrow\Cone(K),
  \qquad
  c(0)=0,
  \qquad
  c(y)=\rho_{K'}(y)\,\theta^{-1}\theta'\bigl(y/\rho_{K'}(y)\bigr)\quad(y\neq0),
\]
is a PL isomorphism for the PL structures of \lk{construction.11.1.31}{Construction\nobreakspace 11.1.31\null } with $\rho_K\circ c=\rho_{K'}$.
For every partition $\{L_q\}$ of $L$ and every $q$,
\[
  c\bigl((0,\infty)\theta'^{-1}(L_q)\bigr)=(0,\infty)\theta^{-1}(L_q),
\]
and $c$ restricts to PL isomorphisms $\Cone_{<\varepsilon}(K')\xrightarrow{\cong}\Cone_{<\varepsilon}(K)$ ($\varepsilon>0$) and $\Cone_{\leq1}(K')\xrightarrow{\cong}\Cone_{\leq1}(K)$.
\end{lemma}
\begin{proof}[prf:conpl-cone-invariance]
If $L=\varnothing$, both cones are $\{0\}$ and $c=\id_{\{0\}}$.
Assume $L\neq\varnothing$, and let $\tau\in K'$ be nonempty.
By \lk{definition.11.1.6}{Definition\nobreakspace 11.1.6\null }, $\theta^{-1}\theta'$ maps $\Delta^\tau$ affinely into a simplex of $K$ and preserves the coordinate sum $1$.
Hence on the orthant face $\R_{\geq0}^\tau$, $c$ is the linear map $y\mapsto\sum_{v\in\tau}y_v\,\theta^{-1}\theta'(v)$, and $\rho_K(c(y))=\sum_{v\in\tau}y_v=\rho_{K'}(y)$.
The same construction applied to $\theta'^{-1}\theta$, which is affine on the compact convex cells $\theta^{-1}\theta'(\Delta^\tau)$, yields the inverse of $c$, linear on the cones over these cells.
Cut each orthant face $\R_{\geq0}^\tau$ and its image $c(\R_{\geq0}^\tau)$ by the radial bands $\{\rho\leq1\}$ and $\{2^{m-1}\leq\rho\leq2^m\}$ ($m\geq1$) of $\rho=\rho_{K'}$ and $\rho=\rho_K$ respectively.
Since $\rho_K\circ c=\rho_{K'}$, the map $c$ sends each of these compact polyhedra onto the corresponding one, with linear inverse.
They form locally finite covers of $\Cone(K')$ and $\Cone(K)$, so $c$ and $c^{-1}$ are PL for the structures of \lk{construction.11.1.31}{Construction\nobreakspace 11.1.31\null } (\lk{proposition.A.11.2}{Proposition\nobreakspace A.11.2\null }).
For $y\neq0$, the identity $c(y)/\rho_K(c(y))=\theta^{-1}\theta'(y/\rho_{K'}(y))$ gives $c((0,\infty)\theta'^{-1}(L_q))=(0,\infty)\theta^{-1}(L_q)$.
The identity $\rho_K\circ c=\rho_{K'}$ gives the restricted PL isomorphisms on $\Cone_{<\varepsilon}$ and $\Cone_{\leq1}$.
\end{proof}

\begin{notation}[Cones on compact polyhedra]
\label{not:sp-compact-polyhedron-cones}
For a compact polyhedron $L$ with a finite triangulation $K$ (\lk{lemma.11.1.12}{Lemma\nobreakspace 11.1.12\null }), write $\Cone(L)=\Cone(K)$, $\Cone_{\leq1}(L)=\Cone_{\leq1}(K)$, $\Cone_{<\varepsilon}(L)=\Cone_{<\varepsilon}(K)$ ($\varepsilon>0$), and $\rho_L=\rho_K$ when $K$ is understood.
By \lk{lemma.11.2.16}{Lemma\nobreakspace 11.2.16\null }, their PL isomorphism types and cone partitions (\lk{definition.11.2.15}{Definition\nobreakspace 11.2.15\null }) do not depend on the choice of $K$.
\end{notation}

\begin{construction}[Naive stratified products and cones]
\label{con:stratified-cone-product}
Let $(X\xrightarrow{s_X}Q)$ and $(Y\xrightarrow{s_Y}R)$ be objects of $\plStrat$ (\lk{definition.11.2.11}{Definition\nobreakspace 11.2.11\null }).
Their \emph{naive stratified product} is the product polyhedron $X\times Y$ (\lk{definition.11.1.22}{Definition\nobreakspace 11.1.22\null }) with the map
\[
  s_X\times s_Y\colon X\times Y\longrightarrow Q\times R,
\]
whose fibres are the pieces $X_q\times Y_r$ of the product partition (\lk{definition.11.2.15}{Definition\nobreakspace 11.2.15\null }).
Let $(L\xrightarrow{s_L}Q)$ be a compact object of $\plStrat$ with a finite triangulation $K$ compatible with $s_L$, and let $Q^{\triangleleft}=Q\cup\{\bot\}$ be $Q$ with a new minimum $\bot$.
The \emph{naive stratified cone} on $L$ is $\Cone(L)$ (\lk{notation.11.2.17}{Notation\nobreakspace 11.2.17\null }) with the map $s\colon\Cone(L)\to Q^{\triangleleft}$ given by $s(0)=\bot$ and $s(z)=q$ for $z\in(0,\infty)L_q$ (\lk{definition.11.2.15}{Definition\nobreakspace 11.2.15\null }).
The restrictions of $s$ stratify $\Cone_{<\varepsilon}(L)$ ($\varepsilon>0$) and $\Cone_{\leq1}(L)$.
\end{construction}

\begin{lemma}[Products of naive PL stratified spaces]
\label{lem:conpl-products-naive}
For $(X\xrightarrow{s_X}Q)$ and $(Y\xrightarrow{s_Y}R)$ in $\plStrat$, the naive stratified product $s_X\times s_Y\colon X\times Y\to Q\times R$ (\lk{construction.11.2.18}{Construction\nobreakspace 11.2.18\null }) is an object of $\plStrat$.
\end{lemma}
\begin{proof}[prf:conpl-products-naive]
\emph{Step~1: $s_X\times s_Y$ is a topological stratification.}
The space $X\times Y$ is Hausdorff and $s_X\times s_Y$ is surjective.
For every $(q,r)\in Q\times R$, the fibre $X_q\times Y_r$ is connected; writing $X_q=U\cap F$ and $Y_r=U'\cap F'$ with $U\subseteq X$, $U'\subseteq Y$ open and $F\subseteq X$, $F'\subseteq Y$ closed gives $X_q\times Y_r=(U\times U')\cap(F\times F')$, so $X_q\times Y_r$ is locally closed.
Products of neighbourhoods meeting finitely many strata of $X$ and $Y$ show local finiteness.
For all $(q,r),(q',r')\in Q\times R$, since $\overline{X_{q'}\times Y_{r'}}=\overline{X_{q'}}\times\overline{Y_{r'}}$ and all strata are nonempty, \lk{section*.1271}{Definition\nobreakspace 11.2.10\null \nobreakspace\textup{{\textup  {(iii)}}\null }} for $s_X$ and $s_Y$ gives the equivalences
\[
  (X_q\times Y_r)\cap\overline{X_{q'}\times Y_{r'}}\neq\varnothing
  \iff (q,r)\leq(q',r')
  \iff X_q\times Y_r\subseteq\overline{X_{q'}\times Y_{r'}}.
\]

\emph{Step~2: $(J,w)$ is compatible with $s_X\times s_Y$.}
Choose triangulations $(K,t)$ of $X$ compatible with $s_X$ and $(L,u)$ of $Y$ compatible with $s_Y$ (\lk{definition.11.2.11}{Definition\nobreakspace 11.2.11\null }); by \lk{lemma.11.2.12}{Lemma\nobreakspace 11.2.12\null }, $s_Xt$ and $s_Yu$ are constant on relative simplex interiors.
Subdividing the prism complex $\{\Delta^\sigma\times\Delta^\tau\}_{\sigma\in K,\tau\in L}$ without new vertices yields a triangulation $(J,w)$ of $X\times Y$ (\lk{lemma.11.1.21}{Lemma\nobreakspace 11.1.21\null }) such that, for every $\rho\in J$, the set $D_\rho=(t\times u)^{-1}w(\Delta^\rho)$ is an affine simplex inside $\Delta^\sigma\times\Delta^\tau\subseteq\R_{\geq0}^{\sigma\sqcup\tau}$ for some $\sigma\in K$ and $\tau\in L$.
By \lk{lemma.11.2.13}{Lemma\nobreakspace 11.2.13\null }, coordinate support on $\R_{\geq0}^{\sigma\sqcup\tau}$ is constant on $\relint D_\rho$.
Hence there exist faces $\sigma'\subseteq\sigma$ and $\tau'\subseteq\tau$ such that $\pr_1(\relint D_\rho)\subseteq\relint\Delta^{\sigma'}$ and $\pr_2(\relint D_\rho)\subseteq\relint\Delta^{\tau'}$.
Thus $(s_X\times s_Y)w$ is constant on every $\relint\Delta^\rho$.
By \lk{lemma.11.2.12}{Lemma\nobreakspace 11.2.12\null }, $(J,w)$ is compatible with $s_X\times s_Y$.
Hence $X\times Y\in\plStrat$ (\lk{definition.11.2.11}{Definition\nobreakspace 11.2.11\null }).
\end{proof}

\begin{lemma}[Cones on naive PL stratified spaces]
\label{lem:conpl-cones-naive}
Let $(L\xrightarrow{s_L}Q)$ be a compact object of $\plStrat$ and let $\varepsilon>0$.
The naive stratified cones $\Cone(L)$, $\Cone_{<\varepsilon}(L)$, and $\Cone_{\leq1}(L)$ of \lk{construction.11.2.18}{Construction\nobreakspace 11.2.18\null } are objects of $\plStrat$ with frontier poset $Q^{\triangleleft}$.
\end{lemma}
\begin{proof}[prf:conpl-cones-naive]
Let $K$ be the finite triangulation of $L$ compatible with $s_L$ in \lk{construction.11.2.18}{Construction\nobreakspace 11.2.18\null }, with vertex set $S$; write $C$ for one of the three cones, and let $I$ be $(0,\infty)$, $(0,\varepsilon)$, or $(0,1]$ respectively.

\emph{Step~1: $s$ is a topological stratification of $C$.}
The mutually inverse homeomorphisms $z\mapsto(\rho_K(z),z/\rho_K(z))$ and $(r,y)\mapsto ry$ identify $C\setminus\{0\}\cong I\times L$, mapping $s^{-1}(q)$ onto $I\times L_q$ for every $q\in Q$.
The space $C\subseteq\R^S$ is Hausdorff and $s$ is surjective.
By compactness and local finiteness of $L$, the strata of $L$ and hence of $C$ are finite in number, so they form a locally finite family.
The apex $\{0\}$ is closed, and for every $q\in Q$, the fibre $s^{-1}(q)\cong I\times L_q$ is connected and locally closed in $C\setminus\{0\}$, hence in $C$.
We have $\overline{\{0\}}=\{0\}$, and for every $q\in Q$ and every $y\in L_q$, $\plainlim_{r\to0}ry=0$, so $\overline{s^{-1}(q)}=\{0\}\cup s^{-1}(Q_{\leq q})$ by \lk{section*.1271}{Definition\nobreakspace 11.2.10\null \nobreakspace\textup{{\textup  {(iii)}}\null }} for $s_L$.
Hence $s$ is a topological stratification of $C$ with frontier poset $Q^{\triangleleft}$.

\emph{Step~2: $(J,w)$ is compatible with $s$.}
Choose a triangulation $(J,w)$ of $C$ as in \lk{construction.11.1.31}{Construction\nobreakspace 11.1.31\null } and \lk{lemma.11.1.15}{Lemma\nobreakspace 11.1.15\null }; each of its simplices is an affine simplex $D\subseteq\R_{\geq0}^\sigma\subseteq\R_{\geq0}^S$ for some $\sigma\in K$.
By \lk{lemma.11.2.13}{Lemma\nobreakspace 11.2.13\null }, $\supp$ is constant on every $\relint D$, equal to either $\varnothing$ (when $D=\{0\}$) or a nonempty face $\tau\subseteq\sigma$.
In the latter case, every $z\in\relint D$ satisfies $z/\rho_K(z)\in\relint\Delta^\tau$, on which $s_L$ is constant (\lk{lemma.11.2.12}{Lemma\nobreakspace 11.2.12\null }).
Thus $s$ is constant on every $\relint D$.
By \lk{lemma.11.2.12}{Lemma\nobreakspace 11.2.12\null }, $(J,w)$ is compatible with $s$.
Hence $C\in\plStrat$ (\lk{definition.11.2.11}{Definition\nobreakspace 11.2.11\null }).
\end{proof}

\needspace{8\baselineskip}
\begin{construction}[Annulus--prism maps]
\label{con:sp-annulus-prism}
Let $K$ be a nonempty finite simplicial complex with ordered vertex set $S=\{1,\ldots,N\}$ ($N\geq1$), and let $0<a<b$.
For $y\in\abs{K}$ and $t\in F_K(a,b)$ (\lk{notation.11.1.29}{Notation\nobreakspace 11.1.29\null }), write the partial sums
\[
  Y_m=\sum_{i=1}^m y_i,
  \qquad
  T_m=\sum_{i=1}^m t_i
  \qquad(0\leq m\leq N),
\]
so that $Y_0=T_0=0$, $Y_N=1$, and $T_N=\rho_K(t)\in[a,b]$.
Write $\Trunc_u^{\mathrm{rev}}(y)$ for the truncated mass of \lk{notation.11.1.32}{Notation\nobreakspace 11.1.32\null } in the reverse vertex order, with the output returned to the original order.
Define
\[
 \Psi_{a,b}\colon[0,1]\times\abs{K}\longrightarrow F_K(a,b),
 \qquad
 \Psi_{a,b}(u,y)=ay+(b-a)\Trunc_u^{\mathrm{rev}}(y).
\]
For $u\in[0,1]$, define piecewise-linear maps
\begin{equations*}[rCl1l]
  f_u(w) & = & aw+(b-a)\min(w,u) & \bigl(w\in[0,1]\bigr),\\
  g_u(x) & = & \max\Bigl(\frac{x}{b},\;\frac{x-(b-a)u}{a}\Bigr) & \bigl(x\in[0,a+(b-a)u]\bigr).
\end{equations*}
With $u(t)=(T_N-a)/(b-a)$ and $Y_m(t)=g_{u(t)}(T_m)=\max\bigl(T_m/b,\;1-(T_N-T_m)/a\bigr)$, define $\Phi_{a,b}\colon F_K(a,b)\to[0,1]\times\abs{K}$ by
\[
  \Phi_{a,b}(t)=\bigl(u(t),\,(Y_i(t)-Y_{i-1}(t))_{i=1}^N\bigr).
\]
For every $c<d$, define $\Phi_{a,b}^{c,d}\colon F_K(a,b)\to[c,d]\times\abs{K}$ by composing the first coordinate of $\Phi_{a,b}$ with $u\mapsto c+(d-c)u$.
\end{construction}

\begin{lemma}[Annulus--prism maps are support-preserving PL isomorphisms]
\label{lem:sp-annulus-prism}
In the notation of \lk{construction.11.2.21}{Construction\nobreakspace 11.2.21\null }:
\begin{enumerate}[label=\textup{(\roman*)}]
  \item\ilb{item:sp-annulus-prism-inverses} The maps $\Psi_{a,b}$ and $\Phi_{a,b}$ are mutually inverse PL isomorphisms satisfying $\supp(\Psi_{a,b}(u,y))=\supp(y)$, $\rho_K(\Psi_{a,b}(u,y))=a+(b-a)u$, $\Psi_{a,b}(0,y)=ay$, and $\Psi_{a,b}(1,y)=by$.
  \item\ilb{item:sp-annulus-prism-rescaled} For every $c<d$, the map
  \[
    \Phi_{a,b}^{c,d}\colon F_K(a,b)\xrightarrow{\;\cong\;}[c,d]\times\abs{K}
  \]
  is a PL isomorphism satisfying $\supp(\pr_{\abs{K}}\Phi_{a,b}^{c,d}(t))=\supp(t)$ for all $t\in F_K(a,b)$, $\Phi_{a,b}^{c,d}(t)=(c,t/a)$ on $\{\rho_K=a\}$, and $\Phi_{a,b}^{c,d}(t)=(d,t/b)$ on $\{\rho_K=b\}$.
\end{enumerate}
\end{lemma}
\begin{proof}[prf:sp-annulus-prism]
\emph{Assertion~\lk{section*.1277}{\textup{{\textup  {(i)}}\null }}.}
The bounds in \lk{section*.1262}{Lemma\nobreakspace 11.1.33\null \nobreakspace\textup{{\textup  {(v)}}\null }} give $ay_i\leq\Psi_{a,b}(u,y)_i\leq by_i$, so $\supp(\Psi_{a,b}(u,y))=\supp(y)\in K$.
The truncated mass has sum $u$ and is respectively $0$ and $y$ at $u=0$ and $u=1$. Hence $\rho_K(\Psi_{a,b}(u,y))=a+(b-a)u$, $\Psi_{a,b}(0,y)=ay$, and $\Psi_{a,b}(1,y)=by$.
In the reverse vertex order the tail sum is the original prefix sum. Telescoping yields $\sum_{i=1}^m\Psi_{a,b}(u,y)_i=f_u(Y_m)$.
The maps $f_u$ and $g_u$ are mutually inverse increasing bijections: $f_u$ has slope $b$ on $[0,u]$ and slope $a$ on $[u,1]$, and $g_u$ has slopes $1/b$ and $1/a$ on the respective images $[0,bu]$ and $[bu,a+(b-a)u]$.
Hence $t_i/b\leq Y_i(t)-Y_{i-1}(t)\leq t_i/a$ for every $1\leq i\leq N$, so $\Phi_{a,b}(t)\in[0,1]\times\abs{K}$ and $\Phi_{a,b}$ is the two-sided inverse of $\Psi_{a,b}$.
On every compact convex prism $[0,1]\times\Delta^\sigma$ ($\sigma\in K$), the finitely many hyperplanes $\{Y_m=u\}$ ($1\leq m\leq N-1$) cut out finitely many compact convex cells on which $\Psi_{a,b}$ is affine (\lk{proposition.A.11.5}{Proposition\nobreakspace A.11.5\null }, \lk{proposition.A.11.7}{Proposition\nobreakspace A.11.7\null }, \lk{definition.11.1.22}{Definition\nobreakspace 11.1.22\null }).
Hence $\Psi_{a,b}$ and its inverse $\Phi_{a,b}$ are PL isomorphisms (\lk{section*.1247}{Lemma\nobreakspace 11.1.17\null \nobreakspace\textup{{\textup  {(i)}}\null }}).

\emph{Assertion~\lk{section*.1278}{\textup{{\textup  {(ii)}}\null }}.}
Composing with the affine isomorphism $u\mapsto c+(d-c)u$ preserves supports and piecewise linearity, and substituting $T_N=a$ or $T_N=b$ gives the two boundary formulas.
\end{proof}

\begin{lemma}[Punctured cones are products with intervals]
\label{lem:sp-punctured-cone-splitting}
Let $L$ be a compact polyhedron with a finite triangulation $K$, and let $\varepsilon>0$.
\begin{enumerate}[label=\textup{(\roman*)}]
  \item\ilb{item:sp-punctured-cone-splitting-maps} There are PL isomorphisms
  \begin{equations*}[c]
    \operatorname{split}\colon\Cone(L)\setminus\{0\}\xrightarrow{\;\cong\;}\R\times L,
    \qquad
    \operatorname{split}_{\leq1}\colon\Cone_{\leq1}(L)\setminus\{0\}\xrightarrow{\;\cong\;}(0,1]\times L,\\
    \operatorname{split}_{<\varepsilon}\colon\Cone_{<\varepsilon}(L)\setminus\{0\}\xrightarrow{\;\cong\;}(0,\varepsilon)\times L,
    \qquad
    \operatorname{split}_{<\varepsilon}^{\R}\colon\Cone_{<\varepsilon}(L)\setminus\{0\}\xrightarrow{\;\cong\;}\R\times L,
  \end{equations*}
  such that $\operatorname{split}_{\leq1}(z)=(1,z)$ for every $z\in\abs{K}=\{\rho_K=1\}$, and each isomorphism $h\colon C\xrightarrow{\cong}I\times L$ above satisfies, for every nonempty $\tau\in K$,
  \[
    h\bigl(\{z\in C:\supp(z)=\tau\}\bigr)=I\times\relint\Delta^\tau.
  \]
  \item\ilb{item:sp-punctured-cone-splitting-labels} Let $\lambda$ be a label map on $L=\abs{K}$ with which $K$ is compatible (\lk{definition.11.2.6}{Definition\nobreakspace 11.2.6\null }).
  For every isomorphism $h\colon C\xrightarrow{\cong}I\times L$ of \lk{section*.1280}{\textup{{\textup  {(i)}}\null }} and every $z\in C$, we have $\lambda(\pr_L h(z))=\lambda(z/\rho_K(z))$.
  Consequently, if $I'\subseteq(0,\infty)$ is the radial range of $C$ (\lk{definition.11.2.15}{Definition\nobreakspace 11.2.15\null }), then $h(I'L_\alpha)=I\times L_\alpha$ for every label locus $L_\alpha$ of $\lambda$.
\end{enumerate}
\end{lemma}
\begin{proof}[prf:sp-punctured-cone-splitting]
If $L=\varnothing$, all four domains and codomains are empty and the assertions hold vacuously.
Assume $L\neq\varnothing$ and order the vertex set of $K$ as $S=\{1,\ldots,N\}$ ($N\geq1$).

\emph{Assertion~\lk{section*.1280}{\textup{{\textup  {(i)}}\null }}.}
By \lk{section*.1278}{Lemma\nobreakspace 11.2.22\null \nobreakspace\textup{{\textup  {(ii)}}\null }}, gluing $\Phi_{2^j,2^{j+1}}^{j,j+1}$ over $j\in\Z$ defines $\operatorname{split}$, and gluing $\Phi_{2^j,2^{j+1}}^{2^j,2^{j+1}}$ over $j<0$ defines $\operatorname{split}_{\leq1}$ with $\operatorname{split}_{\leq1}(z)=(1,z)$ on $\{\rho_K=1\}$.
Put $a_j=\varepsilon 2^{j-1}$ for $j\leq0$ and $a_j=\varepsilon(1-2^{-j-1})$ for $j\geq0$.
Gluing $\Phi_{a_j,a_{j+1}}^{a_j,a_{j+1}}$ and $\Phi_{a_j,a_{j+1}}^{j,j+1}$ over $j\in\Z$ defines $\operatorname{split}_{<\varepsilon}$ and $\operatorname{split}_{<\varepsilon}^{\R}$.
Adjacent formulas agree on their shared level and form locally finite compact gluings on the punctured cones (\lk{proposition.A.11.2}{Proposition\nobreakspace A.11.2\null }, \lk{definition.11.1.16}{Definition\nobreakspace 11.1.16\null }), preserving supports by \lk{section*.1278}{Lemma\nobreakspace 11.2.22\null \nobreakspace\textup{{\textup  {(ii)}}\null }}.

\emph{Assertion~\lk{section*.1281}{\textup{{\textup  {(ii)}}\null }}.}
For every $z\in C$ with $\supp(z)=\tau$, both $z/\rho_K(z)$ and $\pr_L h(z)$ lie in $\relint\Delta^\tau$ by \lk{section*.1280}{\textup{{\textup  {(i)}}\null }}.
Since $\lambda$ is constant on $\relint\Delta^\tau$, we obtain $\lambda(\pr_L h(z))=\lambda(z/\rho_K(z))$, which yields $h(I'L_\alpha)=I\times L_\alpha$.
\end{proof}

\begin{lemma}[Shrinking a cone into a truncation]
\label{lem:sp-cone-shrinking}
Let $L$ be a compact polyhedron with a finite triangulation $K$, and let $\varepsilon>0$.
\begin{enumerate}[label=\textup{(\roman*)}]
  \item\ilb{item:sp-cone-shrinking-labelled} There is a PL isomorphism
  \[
    \operatorname{sh}_\varepsilon\colon\Cone(L)\xrightarrow{\;\cong\;}\Cone_{<\varepsilon}(L)
  \]
  such that:
  \begin{enumerate}[label=\textup{(\alph*)}]
    \item $\operatorname{sh}_\varepsilon(z)=(\varepsilon/2)z$ whenever $\rho_K(z)\leq1$ (in particular, $\operatorname{sh}_\varepsilon(0)=0$);
    \item for every nonempty $\tau\in K$,
    \[
      \operatorname{sh}_\varepsilon\bigl(\{z\in\Cone(K)\setminus\{0\}:\supp(z)=\tau\}\bigr)=\{z\in\Cone_{<\varepsilon}(K)\setminus\{0\}:\supp(z)=\tau\}.
    \]
  \end{enumerate}
  \item\ilb{item:sp-cone-shrinking-labels} Let $\lambda$ be a label map on $L=\abs{K}$ with which $K$ is compatible (\lk{definition.11.2.6}{Definition\nobreakspace 11.2.6\null }).
  Then, for every $z\in\Cone(L)\setminus\{0\}$, $\lambda\bigl(\operatorname{sh}_\varepsilon(z)/\rho_K(\operatorname{sh}_\varepsilon(z))\bigr)=\lambda(z/\rho_K(z))$.
  Consequently, $\operatorname{sh}_\varepsilon\bigl((0,\infty)L_\alpha\bigr)=(0,\varepsilon)L_\alpha$ for every label locus $L_\alpha$ of $\lambda$.
\end{enumerate}
\end{lemma}
\begin{proof}[prf:sp-cone-shrinking]
If $L=\varnothing$, set $\operatorname{sh}_\varepsilon=\id_{\{0\}}$.
Assume $L\neq\varnothing$ and order the vertex set of $K$ as $S=\{1,\ldots,N\}$ ($N\geq1$).

\emph{Assertion~\lk{section*.1283}{\textup{{\textup  {(i)}}\null }}.}
Put $a_j=\varepsilon(1-2^{-j-1})$ for $j\geq0$, so $a_0=\varepsilon/2$.
Define $\operatorname{sh}_\varepsilon(z)=(\varepsilon/2)z$ on $\Cone_{\leq1}(L)$, and on each annulus $F_K(2^j,2^{j+1})$ ($j\geq0$) put
\[
  \operatorname{sh}_\varepsilon=(\Phi_{a_j,a_{j+1}}^{j,j+1})^{-1}\circ\Phi_{2^j,2^{j+1}}^{j,j+1}\colon F_K(2^j,2^{j+1})\xrightarrow{\;\cong\;}F_K(a_j,a_{j+1}).
\]
On every shared level $\{\rho_K=2^j\}$ ($j\geq0$), both adjacent formulas give $z\mapsto(a_j/2^j)z$ (\lk{section*.1278}{Lemma\nobreakspace 11.2.22\null \nobreakspace\textup{{\textup  {(ii)}}\null }}), so they glue locally finitely to the required support-preserving PL isomorphism (\lk{construction.11.1.31}{Construction\nobreakspace 11.1.31\null }, \lk{proposition.A.11.2}{Proposition\nobreakspace A.11.2\null }).

\emph{Assertion~\lk{section*.1284}{\textup{{\textup  {(ii)}}\null }}.}
For every $z\in\Cone(L)\setminus\{0\}$ with $\supp(z)=\tau$, both $z/\rho_K(z)$ and $\operatorname{sh}_\varepsilon(z)/\rho_K(\operatorname{sh}_\varepsilon(z))$ lie in $\relint\Delta^\tau$ by \lk{section*.1283}{\textup{{\textup  {(i)}}\null }}.
Since $\lambda$ is constant on $\relint\Delta^\tau$, the label equality and piece equation follow.
\end{proof}

\subsection{Conical charts and conically-PL stratified spaces}\label{subsec:sp-conical-charts}

To obtain PL manifold structure on strata and strict dimension increase along closures, we introduce conical charts as a local structural condition on partitioned polyhedra.

\begin{definition}[Basic charts]
\label{def:conpl-basic-chart}
Let $X$ be a partitioned polyhedron (\lk{definition.11.2.1}{Definition\nobreakspace 11.2.1\null }), let $x\in X$, and let $L$ be a compact partitioned polyhedron.
A \emph{basic chart} of $X$ at $x$ with \emph{link} $L$ consists of a polyhedron $M=\R^m$ ($m\geq0$) or $M=\R^{m-1}\times[0,\infty)$ ($m\geq1$) equipped with its trivial partition, with $M\times\Cone(L)$ equipped with the product and cone partitions (\lk{definition.11.2.15}{Definition\nobreakspace 11.2.15\null }), open neighbourhoods $U\subseteq X$ of $x$ and $V\subseteq M\times\Cone(L)$ of $(0,0)$, and a PL homeomorphism $\varphi\colon U\xrightarrow{\cong}V$ satisfying the following conditions:
\begin{enumerate}[label=\textup{(\roman*)}]
  \item\ilb{item:conpl-basic-chart-origin} $\varphi(x)=(0,0)$;
  \item\ilb{item:conpl-basic-chart-central} $\varphi$ maps the local component of $x$ in $U$ onto the local component of $(0,0)$ in $V$ of the piece $M\times\{0\}$ (\lk{definition.11.2.2}{Definition\nobreakspace 11.2.2\null });
  \item\ilb{item:conpl-basic-chart-components} the assignment $C\mapsto\varphi(C)$ is a bijection from the local components of $X$ in $U$ onto the local components of $M\times\Cone(L)$ in $V$.
\end{enumerate}
\end{definition}

\begin{definition}[Conically-PL stratified spaces]
\label{def:conical-pl-stratification}
A \emph{conically-PL stratified space} is a partitioned polyhedron $X$ (\lk{definition.11.2.1}{Definition\nobreakspace 11.2.1\null }) whose pieces, called \emph{strata}, satisfy the following conditions:
\begin{enumerate}[label=\textup{(\roman*)}]
  \item each stratum is connected;
  \item there exists a triangulation $(K,t)$ of $X$ compatible with the partition;
  \item every point $x\in X$ admits a basic chart (\lk{definition.11.2.25}{Definition\nobreakspace 11.2.25\null }) whose link $L$ is a compact conically-PL stratified space with $\dim L\leq\dim_x X-1$ (\lk{definition.11.1.11}{Definition\nobreakspace 11.1.11\null }).
\end{enumerate}
The definition proceeds by induction on $\dim_x X$, starting from $\varnothing$ in dimension $-1$.
A \emph{stratified PL map} $f\colon X\to Y$ is a PL map sending each stratum of $X$ into a single stratum of $Y$, and a \emph{stratified PL isomorphism} is a stratified PL map with a stratified PL inverse; these objects and morphisms form the category $\PLStrat$.
\end{definition}

\begin{remark}[Comparison with PL CS sets]
\label{rem:conpl-pl-cs-comparison}
Let $X\in\PLStrat$ be second-countable and finite-dimensional, with strata of empty manifold boundary.
The unions $X^i$ of strata of dimension at most $i$ form a finite filtration by closed PL subspaces (\lk{lemma.11.2.41}{Lemma\nobreakspace 11.2.41\null }), and the difference $X^i\setminus X^{i-1}$ is a PL $i$-manifold (\lk{proposition.11.2.31}{Proposition\nobreakspace 11.2.31\null }).
Let $x\in X^i\setminus X^{i-1}$, and let $S_x$ be the stratum containing $x$.
A shrunk basic chart at $x$ with compact link $L$, composed with a shrinking of its cone (\lk{lemma.11.2.30}{Lemma\nobreakspace 11.2.30\null }, \lk{lemma.11.2.38}{Lemma\nobreakspace 11.2.38\null }), gives a PL isomorphism $h\colon B\times\Cone(L)\xrightarrow{\cong}N$ from the product with an open $i$-box $B$ onto an open neighbourhood $N$ of $x$.
It satisfies $h(B\times\{0\})=N\cap S_x$ and maps each piece $B\times(0,\infty)L_q$ into a stratum of dimension $i+1+\dim L_q$.
Let $L^k$ be the union of the strata of $L$ of dimension at most $k$.
Then $h(B\times\Cone(L^k))=N\cap X^{i+k+1}$ for every $k\geq-1$, so $X$ is a PL CS set (\cite[{Definition~2.3.1, p.~28}]{Fri20} and \cite[{\S2.5, p.~42}]{Fri20}).
A second-countable finite-dimensional polyhedron with the skeletal filtration of a chosen triangulation is also a PL CS set \cite[{proof of Lemma~2.5.17, p.~43}]{Fri20}.
In conical PL stratifications the strata are connected and may have boundary, as in the rows of \lk{lemma.11.4.7}{Lemma\nobreakspace 11.4.7\null }.
\end{remark}

\begin{lemma}[Corners are half-spaces]
\label{lem:conpl-corner-straightening}
\leavevmode
\begin{enumerate}[label=\textup{(\roman*)}]
  \item\ilb{item:conpl-corner-straightening-quadrant} The map
  \[
    [0,\infty)^2\xrightarrow{\;\cong\;}\R\times[0,\infty),
    \qquad (x,y)\longmapsto\bigl(x-y,\min(x,y)\bigr),
  \]
  is a PL isomorphism fixing $(0,0)$, with inverse $(u,v)\mapsto(\max(u,0)+v,\max(-u,0)+v)$.
  \item\ilb{item:conpl-corner-straightening-products} For $R_1\in\{\R^{m_1},\R^{m_1-1}\times[0,\infty)\}$ and $R_2\in\{\R^{m_2},\R^{m_2-1}\times[0,\infty)\}$ with $d=m_1+m_2$, there is a PL isomorphism fixing $0$ from $R_1\times R_2$ onto $\R^d$ if $\partial R_1=\partial R_2=\varnothing$, and onto $\R^{d-1}\times[0,\infty)$ otherwise.
\end{enumerate}
\end{lemma}
\begin{proof}[prf:conpl-corner-straightening]
\emph{Assertion~\lk{section*.1289}{\textup{{\textup  {(i)}}\null }}.}
Both formulas are linear on the two closed regions $\{x\geq y\}$ and $\{x\leq y\}$ of $[0,\infty)^2$ and $\{u\geq0\}$ and $\{u\leq0\}$ of $\R\times[0,\infty)$, fix $(0,0)$, and compose to the identity in both orders.

\emph{Assertion~\lk{section*.1290}{\textup{{\textup  {(ii)}}\null }}.}
If at most one of $\partial R_1$ and $\partial R_2$ is nonempty, permute factors.
If both are nonempty, permute the two half-line factors together and apply \lk{section*.1289}{\textup{{\textup  {(i)}}\null }}.
\end{proof}

\begin{definition}[Shrunk basic charts]
\label{def:conpl-shrunk-chart}
A basic chart $\varphi\colon U_0\xrightarrow{\cong}V$ (\lk{definition.11.2.25}{Definition\nobreakspace 11.2.25\null }) is \emph{shrunk} if $V=V'\times\Cone_{<\varepsilon}(L)$ for some $\varepsilon>0$ and some connected open box $V'\subseteq M$ of the form $(-\delta,\delta)^m$ or $(-\delta,\delta)^{m-1}\times[0,\delta)$ with $\delta>0$.
\end{definition}

\begin{lemma}[Shrunk basic charts]
\label{lem:conpl-shrunk-charts}
Let $X$ be a partitioned polyhedron (\lk{definition.11.2.1}{Definition\nobreakspace 11.2.1\null }), and let $x\in X$ lie in the piece $S_x$.
\begin{enumerate}[label=\textup{(\roman*)}]
  \item\ilb{item:conpl-shrunk-charts-arbitrarily-small-compact-links} Let $\varphi\colon U\xrightarrow{\cong}V\subseteq M\times\Cone(L)$ be a basic chart of $X$ at $x$ (\lk{definition.11.2.25}{Definition\nobreakspace 11.2.25\null }) with $m=\dim M$ and compact link $L\in\PLStrat$.
  For every $\delta>0$ and every $\varepsilon>0$, if the connected open box $V'\subseteq M$ around $0$ of the form $(-\delta,\delta)^m$ or $(-\delta,\delta)^{m-1}\times[0,\delta)$ satisfies $V'\times\Cone_{<\varepsilon}(L)\subseteq V$, then the restriction of $\varphi$ to $\varphi^{-1}(V'\times\Cone_{<\varepsilon}(L))$ is a shrunk basic chart of $X$ at $x$ (\lk{definition.11.2.29}{Definition\nobreakspace 11.2.29\null }); every neighbourhood of $x$ contains such a chart domain.
  \item\ilb{item:conpl-shrunk-charts-conical-existence} If $X\in\PLStrat$ (\lk{definition.11.2.26}{Definition\nobreakspace 11.2.26\null }), then every neighbourhood of $x$ contains the domain of a shrunk basic chart of $X$ at $x$ whose link $L'\in\PLStrat$ is compact and satisfies $\dim L'\leq\dim_x X-1$.
  \item\ilb{item:conpl-shrunk-charts-strata-conical} Let $\varphi\colon U_0\xrightarrow{\cong}V'\times\Cone_{<\varepsilon}(L)$ be a shrunk basic chart of $X$ at $x$ with compact link $L\in\PLStrat$.
  Then $S_x\cap U_0=\varphi^{-1}(V'\times\{0\})$, and for every piece $S'\neq S_x$ of $X$, the connected components of $S'\cap U_0$ are finitely many sets $\varphi^{-1}(V'\times(0,\varepsilon)L_q)$ with $L_q$ a stratum of $L$.
\end{enumerate}
\end{lemma}
\begin{proof}[prf:conpl-shrunk-charts]
Let $\varphi\colon U\xrightarrow{\cong}V\subseteq M\times\Cone(L)$ be a basic chart of $X$ at $x$ with compact link $L\in\PLStrat$, let $V'\subseteq M$ be a connected open box around $0$ as in \lk{section*.1292}{\textup{{\textup  {(i)}}\null }}, let $\varepsilon>0$, and suppose $N=V'\times\Cone_{<\varepsilon}(L)\subseteq V$.
Put $U_0=\varphi^{-1}(N)$.

\emph{Claim: the local components of $X$ in $U_0$ are the preimages of $V'\times\{0\}$ and $V'\times(0,\varepsilon)L_q$ ($L_q$ a stratum of $L$), and $\varphi^{-1}(V'\times\{0\})=S_x\cap U_0$.}
Compactness of $L$ gives a finite triangulation compatible with its strata (\lk{lemma.11.1.12}{Lemma\nobreakspace 11.1.12\null }), hence finitely many nonempty strata $L_q$.
The central slice $V'\times\{0\}$ and the radial pieces $V'\times(0,\varepsilon)L_q$ are connected: radial coordinates identify each radial piece with $V'\times(0,\varepsilon)\times L_q$ (\lk{definition.11.1.28}{Definition\nobreakspace 11.1.28\null }), and every $L_q$ is connected (\lk{definition.11.2.26}{Definition\nobreakspace 11.2.26\null }).
Each piece of $N$ is the intersection of $N$ with one piece of $M\times\Cone(L)$, so it lies in one local component of $M\times\Cone(L)$ in $V$, and distinct pieces of $N$ lie in distinct pieces of $M\times\Cone(L)$.
By \lk{section*.1288}{Definition\nobreakspace 11.2.25\null \nobreakspace\textup{{\textup  {(iii)}}\null }}, their preimages lie in distinct local components of $X$ in $U$.
Fix a piece $S$ of $X$, and let $C$ be a connected component of $S\cap U$ that meets $U_0$.
Then $C$ is closed in $S\cap U$, and $\varphi(C)$ is a connected component of $P\cap V$ for a piece $P$ of $M\times\Cone(L)$.
Since $P\cap N$ is connected and meets $\varphi(C)$, we have $C\cap U_0=\varphi^{-1}(P\cap N)$.
There are finitely many such sets, so each of them is clopen in $S\cap U_0$.
The central preimage lies in $S_x$ and contains $x$.
Every radial piece accumulates at $(0,0)$, so its preimage cannot be another clopen component of $S_x\cap U_0$.
This proves the claim, including when $L=\varnothing$.

\emph{Assertion~\lk{section*.1292}{\textup{{\textup  {(i)}}\null }}.}
By the claim, $\varphi|_{U_0}\colon U_0\xrightarrow{\cong}N$ satisfies \lk{definition.11.2.25}{Definition\nobreakspace 11.2.25\null }, so it is a shrunk basic chart of $X$ at $x$.
Compactness of $L$ makes the radial truncations $\Cone_{<\varepsilon}(L)$ a neighbourhood basis of $0$ in $\Cone(L)$, so every neighbourhood of $x$ contains a set $U_0=\varphi^{-1}(N)$ as above.

\emph{Assertion~\lk{section*.1293}{\textup{{\textup  {(ii)}}\null }}.}
When $X\in\PLStrat$, \lk{definition.11.2.26}{Definition\nobreakspace 11.2.26\null } supplies a basic chart of $X$ at $x$ with compact link $L'\in\PLStrat$ satisfying $\dim L'\leq\dim_x X-1$, to which \lk{section*.1292}{\textup{{\textup  {(i)}}\null }} applies.

\emph{Assertion~\lk{section*.1294}{\textup{{\textup  {(iii)}}\null }}.}
Apply the claim with $U=U_0$ and $V=N$.
\end{proof}

\begin{proposition}[Strata and the frontier property]
\label{prop:conpl-strata-frontier}
Let $X\in\PLStrat$ (\lk{definition.11.2.26}{Definition\nobreakspace 11.2.26\null }).
\begin{enumerate}[label=\textup{(\roman*)}]
  \item\ilb{item:conpl-strata-frontier-local-polyhedrality-manifold-structure} Every stratum $S$ of $X$ is a locally closed, locally polyhedral subset of $X$ and a connected PL manifold with boundary of pure dimension $\dim S\geq0$.
  \item\ilb{item:conpl-strata-frontier-local-finiteness-dimension-inequality} The strata of $X$ form a locally finite family, and if $S\cap\overline{S'}\neq\varnothing$ for strata $S\neq S'$, then $S\subseteq\overline{S'}$ and $\dim S<\dim S'$.
\end{enumerate}
\end{proposition}
\begin{proof}[prf:conpl-strata-frontier]
Fix a triangulation $(K,t)$ of $X$ compatible with its strata.

\emph{Assertion~\lk{section*.1296}{\textup{{\textup  {(i)}}\null }}.}
Let $S$ be a stratum and let $x\in S$.
Choose a shrunk basic chart $\varphi\colon U_0\xrightarrow{\cong}V'\times\Cone_{<\varepsilon}(L)$ at $x$ (\lk{section*.1293}{Lemma\nobreakspace 11.2.30\null \nobreakspace\textup{{\textup  {(ii)}}\null }}).
By \lk{section*.1294}{Lemma\nobreakspace 11.2.30\null \nobreakspace\textup{{\textup  {(iii)}}\null }}, $S\cap U_0=\varphi^{-1}(V'\times\{0\})$ is closed in $U_0$ and PL homeomorphic to $V'$.
Applying this at every point of $S$ shows that $S$ is open in its closure $\overline{S}$, which by local finiteness is the closed subpolyhedron formed by the closed simplices of $K$ whose relative interiors lie in $S$ together with their faces (\lk{lemma.11.1.5}{Lemma\nobreakspace 11.1.5\null }); hence $S$ is locally polyhedral (\lk{definition.11.1.18}{Definition\nobreakspace 11.1.18\null }).
The central charts give $S$ a PL manifold structure with boundary: each chart is an open subset of Euclidean space or a half-space, and the transitions are PL.
The local dimension is locally constant since a nonempty open subset of either $m$-dimensional model has local dimension $m$ and PL isomorphisms preserve local dimension (\lk{definition.11.1.11}{Definition\nobreakspace 11.1.11\null }).
Because $S$ is connected, its dimension is constant.

\emph{Assertion~\lk{section*.1297}{\textup{{\textup  {(ii)}}\null }}.}
Local finiteness of $K$ makes the strata locally finite (\lk{lemma.11.1.5}{Lemma\nobreakspace 11.1.5\null }).
Let $x\in S_x\cap\overline{S'}$ for a stratum $S'\neq S_x$, and choose $\varphi$ as above at $x$.
By \lk{section*.1294}{Lemma\nobreakspace 11.2.30\null \nobreakspace\textup{{\textup  {(iii)}}\null }}, $S'$ meets $U_0$ in at least one radial piece $\varphi^{-1}(V'\times(0,\varepsilon)L_q)$.
Fix $\ell\in L_q$.
The points $(v,s\ell)$ with $v\in V'$ and $0<s<\varepsilon$ approach every $(v,0)$, so $S_x\cap\overline{S'}$ contains $S_x\cap U_0$.
This intersection is both open and closed in connected $S_x$, hence equals $S_x$.
Moreover, $(v,s)\mapsto\varphi^{-1}(v,s\ell)$ is a PL embedding of the $(\dim S_x+1)$-dimensional polyhedron $V'\times(0,\varepsilon)$ into $S'$, since the ray through $\ell$ is linear in the homogeneous cone.
Thus $\dim S'>\dim S_x$.
\end{proof}

\begin{corollary}[Conically-PL spaces are naive PL stratified]
\label{cor:conpl-naive-stratification}
For every $X\in\PLStrat$, the relation $S\leq S'$ defined by $S\subseteq\overline{S'}$ is a partial order on the set $Q_X$ of strata making $X\to Q_X$ an object of $\plStrat$ (\lk{definition.11.2.11}{Definition\nobreakspace 11.2.11\null }).
Moreover, the functor $\PLStrat\to\plStrat$, $X\mapsto(X\to Q_X)$, is fully faithful with replete essential image.
\end{corollary}
\begin{proof}[prf:conpl-naive-stratification]
The frontier relation is reflexive and transitive, and the strict dimension inequality of \lk{section*.1297}{Proposition\nobreakspace 11.2.31\null \nobreakspace\textup{{\textup  {(ii)}}\null }} gives antisymmetry.
Local closedness, local finiteness, and the frontier property (\lk{proposition.11.2.31}{Proposition\nobreakspace 11.2.31\null }) make $X\to Q_X$ a topological stratification (\lk{definition.11.2.10}{Definition\nobreakspace 11.2.10\null }).
A triangulation of $X$ compatible with its strata (\lk{definition.11.2.26}{Definition\nobreakspace 11.2.26\null }) has $X\to Q_X$ constant on every relative simplex interior; by \lk{lemma.11.2.12}{Lemma\nobreakspace 11.2.12\null }, this triangulation is compatible with $X\to Q_X$.
Hence $(X\to Q_X)\in\plStrat$.
If a PL map $f\colon X\to Y$ sends strata to strata, continuity gives $f(S)\subseteq\overline{f(S')}$ whenever $S\leq S'$.
The frontier property in $Y$ makes the induced map of posets monotone, so the functor is fully faithful.
Transporting triangulations and basic charts along an isomorphism in $\plStrat$ preserves \lk{definition.11.2.26}{Definition\nobreakspace 11.2.26\null }, proving repleteness.
\end{proof}

\begin{corollary}[Shrunk basic charts are stratified PL isomorphisms]
\label{cor:conpl-shrunk-charts-stratified}
Let $X\in\PLStrat$ and let $\varphi\colon U_0\xrightarrow{\cong}V'\times\Cone_{<\varepsilon}(L)$ be a shrunk basic chart of $X$ (\lk{definition.11.2.29}{Definition\nobreakspace 11.2.29\null }) with compact link $L\in\PLStrat$.
Then
\[
  \varphi\colon X|_{U_0}\xrightarrow{\;\cong\;}(M\times\Cone(L))|_{V'\times\Cone_{<\varepsilon}(L)}
\]
is a stratified PL isomorphism (\lk{definition.11.2.14}{Definition\nobreakspace 11.2.14\null }).
\end{corollary}
\begin{proof}[prf:conpl-shrunk-charts-stratified]
Put $N=V'\times\Cone_{<\varepsilon}(L)$.
By \lk{corollary.11.2.32}{Corollary\nobreakspace 11.2.32\null }, $L\in\plStrat$.
A triangulation of $L$ compatible with its strata induces compatible cone and product triangulations on $M\times\Cone(L)$, and restriction to $N$ preserves compatibility (\lk{lemma.11.2.20}{Lemma\nobreakspace 11.2.20\null }, \lk{lemma.11.2.19}{Lemma\nobreakspace 11.2.19\null }, \lk{lemma.11.1.15}{Lemma\nobreakspace 11.1.15\null }).
The frontier condition on $L$ implies the frontier condition on $N$: the slice $V'\times\{0\}$ lies in the closure of every radial piece, and closure incidence among radial pieces is inherited from $L$.
Via $\varphi$ the same holds on $U_0$.
By \lk{section*.1294}{Lemma\nobreakspace 11.2.30\null \nobreakspace\textup{{\textup  {(iii)}}\null }}, $\varphi$ maps the strata of $X|_{U_0}$ bijectively onto those of $(M\times\Cone(L))|_N$, so $\varphi$ is a stratified PL isomorphism.
\end{proof}

\subsection{Restrictions, parameters, and pullbacks}\label{sec:conical-restrictions}

\begin{definition}[Conical points]
\label{def:conpl-conical-point}
Let $(X,\mathcal X)$ be a triangulated partition (\lk{definition.11.2.5}{Definition\nobreakspace 11.2.5\null }).
A point $x\in X$ is \emph{conical} for $\mathcal X$ if it admits a basic chart of $(X,\mathcal X)$ (\lk{definition.11.2.25}{Definition\nobreakspace 11.2.25\null }) whose link is a compact object of $\PLStrat$ of dimension at most $\dim_x X-1$.
\end{definition}

\begin{lemma}[Pointwise open restriction]
\label{lem:conpl-pointwise-open-restriction}
Let $(X,\mathcal X)$ be a triangulated partition (\lk{definition.11.2.5}{Definition\nobreakspace 11.2.5\null }), and let $W\subseteq X$ be open.
If every point of $W$ is conical for $\mathcal X$ (\lk{definition.11.2.34}{Definition\nobreakspace 11.2.34\null }), then $(W,\mathcal X|_W)\in\PLStrat$ (\lk{definition.11.2.26}{Definition\nobreakspace 11.2.26\null }).
\end{lemma}
\begin{proof}[prf:conpl-pointwise-open-restriction]
Let $(K,t)$ be a triangulation of $X$ compatible with $\mathcal X$.
By \lk{lemma.11.1.15}{Lemma\nobreakspace 11.1.15\null }, $W$ admits a triangulation $(J,u)$ such that for every $\tau\in J$, $u|_{\Delta^\tau}$ is an affine embedding into $t(\Delta^\sigma)$ for some $\sigma\in K$.
For every $\tau\in J$, the barycentric support calculation in $\Delta^\sigma$ places $u(\relint\Delta^\tau)$ in the relative interior of a single face of $t(\Delta^\sigma)$ (\lk{lemma.11.2.13}{Lemma\nobreakspace 11.2.13\null }), hence in a single piece $A\in\mathcal X$; because $u(\relint\Delta^\tau)$ is connected, it lies in a single connected component of $A\cap W$, that is, a single piece of $\mathcal X|_W$.
Thus $(W,\mathcal X|_W)$ is a triangulated partition.

Fix $x\in W$.
By \lk{section*.1292}{Lemma\nobreakspace 11.2.30\null \nobreakspace\textup{{\textup  {(i)}}\null }}, the basic chart of $(X,\mathcal X)$ at $x$ restricts to a shrunk basic chart $\varphi\colon U_0\xrightarrow{\cong}V'\times\Cone_{<\varepsilon}(L)$ with $U_0\subseteq W$ and the same compact link $L\in\PLStrat$.
By \lk{lemma.11.2.3}{Lemma\nobreakspace 11.2.3\null }, the local components of $(W,\mathcal X|_W)$ in $U_0$ coincide with the local components of $(X,\mathcal X)$ in $U_0$, so $\varphi$ is a basic chart of $(W,\mathcal X|_W)$ at $x$ with link $L$.
Since $W$ is open in $X$, we have $\dim_x W=\dim_x X$, so $\dim L\leq\dim_x W-1$.
Therefore $(W,\mathcal X|_W)\in\PLStrat$ by \lk{definition.11.2.26}{Definition\nobreakspace 11.2.26\null }.
\end{proof}

\begin{lemma}[Open restrictions]
\label{lem:conical-open-restrictions}
For every $X\in\PLStrat$ and every open subset $O\subseteq X$, the induced restriction of \lk{definition.11.2.14}{Definition\nobreakspace 11.2.14\null } gives $X|_O\in\PLStrat$.
\end{lemma}
\begin{proof}[prf:conical-open-restrictions]
Let $\mathcal X$ be the partition of $X$ into its strata.
Every point of $X$ is conical for $\mathcal X$ (\lk{definition.11.2.26}{Definition\nobreakspace 11.2.26\null }, \lk{definition.11.2.34}{Definition\nobreakspace 11.2.34\null }), so $(O,\mathcal X|_O)\in\PLStrat$ by \lk{lemma.11.2.35}{Lemma\nobreakspace 11.2.35\null } with $W=O$.
Its associated object of $\plStrat$ (\lk{corollary.11.2.32}{Corollary\nobreakspace 11.2.32\null }) is $X|_O$ (\lk{definition.11.2.14}{Definition\nobreakspace 11.2.14\null }).
\end{proof}

\begin{lemma}[Manifold parameters]
\label{lem:manifold-parameters}
If $B\in\PLStrat$ and $M$ is a PL manifold with boundary partitioned into its connected components, then $B\times M\in\PLStrat$.
\end{lemma}
\begin{proof}[prf:manifold-parameters]
The components $M_\alpha$ of $M$ are clopen, so $M\in\plStrat$, and $B\times M\in\plStrat$ with the product strata $B_q\times M_\alpha$ (\lk{corollary.11.2.32}{Corollary\nobreakspace 11.2.32\null }, \lk{lemma.11.2.19}{Lemma\nobreakspace 11.2.19\null }).
At $(b,y)\in B\times M$, fix a basic chart $U_B\xrightarrow{\cong}V_B\subseteq R_1\times\Cone(L)$ of $B$ at $b$ (\lk{definition.11.2.26}{Definition\nobreakspace 11.2.26\null }) and a connected manifold chart $U_M\xrightarrow{\cong}V_M\subseteq R_2$ of $M$ inside the component of $y$ sending $y\mapsto0$, where $R_1$ and $R_2$ are Euclidean or half-space models.
Such a chart of $M$ exists: with $r=\dim R_2$, translate a chart in $\R^r$, or along $\partial R_2=\R^{r-1}\times\{0\}$ when $R_2$ is a half-space (\lk{convention.11.1.34}{Convention\nobreakspace 11.1.34\null }, \lk{proposition.A.11.14}{Proposition\nobreakspace A.11.14\null }).
Cross the two charts.
With $d=\dim R_1+\dim R_2$, \lk{section*.1290}{Lemma\nobreakspace 11.2.28\null \nobreakspace\textup{{\textup  {(ii)}}\null }} gives a PL isomorphism fixing $0$ from $R_1\times R_2$ onto $\R^d$ or $\R^{d-1}\times[0,\infty)$, and $\dim L\leq\dim_b B-1\leq\dim_{(b,y)}(B\times M)-1$ (\lk{definition.11.1.11}{Definition\nobreakspace 11.1.11\null }).
After permuting factors, the product chart is a basic chart of $B\times M$ at $(b,y)$.
Hence $B\times M\in\PLStrat$.
\end{proof}

\begin{lemma}[Conicality of open, truncated, and closed unit cones]
\label{lem:sp-cones-conical}
Let $L\in\PLStrat$ be compact with a finite triangulation $K$, and let $\varepsilon>0$.
The partitioned cones $\Cone(L)$, $\Cone_{<\varepsilon}(L)$, and $\Cone_{\leq1}(L)$ of \lk{definition.11.2.15}{Definition\nobreakspace 11.2.15\null } belong to $\PLStrat$ with frontier poset $Q_L^{\triangleleft}$.
The map $\operatorname{sh}_\varepsilon\colon\Cone(L)\xrightarrow{\cong}\Cone_{<\varepsilon}(L)$ of \lk{section*.1283}{Lemma\nobreakspace 11.2.24\null \nobreakspace\textup{{\textup  {(i)}}\null }} can be chosen to be an isomorphism in $\PLStrat$ with
\[
  \operatorname{sh}_\varepsilon(S)=S\cap\Cone_{<\varepsilon}(L)
  \qquad\text{for every stratum }S\text{ of }\Cone(L).
\]
If $K$ is compatible with the strata of $L$, every choice has this property.
\end{lemma}
\begin{proof}[prf:sp-cones-conical]
If $L=\varnothing$, all three cones equal $\{0\}\in\PLStrat$ ($M=\R^0$, link $\varnothing$) and $\operatorname{sh}_\varepsilon=\id$.
Assume $L\neq\varnothing$.

\emph{Step~1: the assertions hold when $K$ is compatible with the strata of $L$.}
By \lk{corollary.11.2.32}{Corollary\nobreakspace 11.2.32\null } and \lk{lemma.11.2.20}{Lemma\nobreakspace 11.2.20\null }, all three cones lie in $\plStrat$ with frontier poset $Q_L^{\triangleleft}$.
Let $C$ be $\Cone(L)$ or $\Cone_{\leq1}(L)$, and let $I$ be $\R$ or $(0,1]$ respectively.
The identity of the open subset $\Cone_{<1}(L)$ is a basic chart of $C$ at $0$ with link $L$, and $\dim L=\dim_0C-1$.
The triangulation $K$ is compatible with the label map $L\to Q_L$, so \lk{section*.1281}{Lemma\nobreakspace 11.2.23\null \nobreakspace\textup{{\textup  {(ii)}}\null }} identifies the open subset $C\setminus\{0\}$ and its pieces with $I\times L$ and its product pieces.
Since $I\times L\in\PLStrat$ (\lk{lemma.11.2.37}{Lemma\nobreakspace 11.2.37\null }), this supplies basic charts of $C$ at every nonzero point.
Hence $C\in\PLStrat$ (\lk{definition.11.2.26}{Definition\nobreakspace 11.2.26\null }), and $\Cone_{<\varepsilon}(L)=\Cone(L)|_{\Cone_{<\varepsilon}(L)}\in\PLStrat$ by \lk{lemma.11.2.36}{Lemma\nobreakspace 11.2.36\null }.
By \lk{section*.1284}{Lemma\nobreakspace 11.2.24\null \nobreakspace\textup{{\textup  {(ii)}}\null }}, $\operatorname{sh}_\varepsilon\bigl((0,\infty)L_q\bigr)=(0,\varepsilon)L_q$ for every $q\in Q_L$, so $\operatorname{sh}_\varepsilon$ is an isomorphism in $\PLStrat$ with the stated property.

\emph{Step~2: the assertions hold for every $K$.}
Choose a finite common refinement $J$ of $K$ and a triangulation of $L$ compatible with its strata (\lk{section*.1240}{Lemma\nobreakspace 11.1.13\null \nobreakspace\textup{{\textup  {(i)}}\null }}, \lk{lemma.11.1.12}{Lemma\nobreakspace 11.1.12\null }).
The relative interior of each simplex of $J$ lies in the relative interior of a single simplex of each of the two coarser triangulations (\lk{lemma.11.2.13}{Lemma\nobreakspace 11.2.13\null }), so $J$ is compatible with the strata.
The PL isomorphism $c\colon\Cone(J)\xrightarrow{\cong}\Cone(K)$ of \lk{lemma.11.2.16}{Lemma\nobreakspace 11.2.16\null } preserves the radial functions, the truncations, and the pieces, so the three cones on $K$ belong to $\PLStrat$ by Step~1.
Let $\operatorname{sh}'_\varepsilon$ be a map of \lk{section*.1283}{Lemma\nobreakspace 11.2.24\null \nobreakspace\textup{{\textup  {(i)}}\null }} for $J$.
Then $\operatorname{sh}_\varepsilon=c\circ\operatorname{sh}'_\varepsilon\circ c^{-1}$ is an isomorphism in $\PLStrat$ with the stated property.
It is multiplication by $\varepsilon/2$ on $\{\rho_K\leq1\}$, because $c$ is homogeneous and preserves the radial function.
It preserves supports in $K$, because $\operatorname{sh}'_\varepsilon$ preserves supports in $J$ and the support of $z$ in $J$ determines that of $c(z)$ in $K$.
\end{proof}

\begin{definition}[Parameter polytopes]
\label{def:flfam-parameter-polytope}
A \emph{parameter polytope} is a nonempty compact convex polytope $P$ equipped with the trivial partition $\{P\}$ (\lk{definition.11.2.1}{Definition\nobreakspace 11.2.1\null }).
\end{definition}

\begin{lemma}[Convex parameter polytopes]
\label{lem:sp-convex-polytope-manifold}
Every $d$-dimensional parameter polytope $P\subseteq\R^N$ (\lk{definition.11.2.39}{Definition\nobreakspace 11.2.39\null }) is a connected PL $d$-manifold with boundary, and for every $B\in\PLStrat$, $B\times P\in\PLStrat$.
\end{lemma}
\begin{proof}[prf:sp-convex-polytope-manifold]
Because $P$ is a linear $d$-cell (\lk{definition.11.1.36}{Definition\nobreakspace 11.1.36\null }), it is a PL $d$-ball and a connected PL $d$-manifold with boundary by \lk{proposition.A.11.16}{Proposition\nobreakspace A.11.16\null } and \lk{proposition.A.11.15}{Proposition\nobreakspace A.11.15\null }.
By \lk{lemma.11.2.37}{Lemma\nobreakspace 11.2.37\null }, $B\times P\in\PLStrat$ for every $B\in\PLStrat$.
\end{proof}

\begin{lemma}[Closed unions of strata]
\label{lem:closed-stratum-unions}
Let $X\in\PLStrat$ with frontier poset $Q$ (\lk{corollary.11.2.32}{Corollary\nobreakspace 11.2.32\null }), let $D\subseteq Q$ be downward closed, and let $X_D=\bigcup_{q\in D}X_q$, partitioned into the strata $X_q$ ($q\in D$).
Then $X_D$ is a closed subpolyhedron of $X$ and $X_D\in\PLStrat$.
\end{lemma}
\begin{proof}[prf:closed-stratum-unions]
A triangulation of $X$ compatible with its strata realizes $X_D$ as a closed subpolyhedron with a compatible triangulation (\lk{definition.11.2.11}{Definition\nobreakspace 11.2.11\null }).
We prove by induction on $d\geq-1$ that, for every $X\in\PLStrat$, every downward-closed subset $D\subseteq Q_X$, and every $x\in X_D$ with $\dim_x X\leq d$, the point $x$ admits a basic chart of $X_D$ whose link is a compact object of $\PLStrat$ of dimension at most $\dim_x(X_D)-1$ (in particular, if $\dim X\leq d$, then $X_D\in\PLStrat$).
The base case $d=-1$ is vacuous.
Let $d\geq0$, assume the claim below $d$, and let $x\in X_D$ satisfy $\dim_x X\leq d$.
Choose a shrunk basic chart $\varphi\colon U_0\xrightarrow{\cong}V'\times\Cone_{<\varepsilon}(L)$ of $X$ at $x$ (\lk{section*.1293}{Lemma\nobreakspace 11.2.30\null \nobreakspace\textup{{\textup  {(ii)}}\null }}), where $L\in\PLStrat$ is compact with $\dim L\leq\dim_x X-1\leq d-1$.
For each $r\in Q_L$, the radial piece $\varphi^{-1}(V'\times(0,\varepsilon)L_r)$ lies in a single stratum $X_{q(r)}$.
For $r_1\leq r_2$ in $Q_L$,
\[
  L_{r_1}\subseteq\overline{L_{r_2}}
  \implies X_{q(r_1)}\cap\overline{X_{q(r_2)}}\neq\varnothing
  \implies q(r_1)\leq q(r_2).
\]
Thus $D'=\{r\in Q_L:q(r)\in D\}$ is downward closed in $Q_L$.
Moreover, $\varphi(X_D\cap U_0)=V'\times\Cone_{<\varepsilon}(L_{D'})$, and $\varphi$ maps the local components of $X_D$ in $X_D\cap U_0$ bijectively onto the pieces of $V'\times\Cone_{<\varepsilon}(L_{D'})$.
Because $\dim L\leq d-1$, the induction hypothesis gives $L_{D'}\in\PLStrat$, and $L_{D'}$ is compact as a closed subset of $L$.
By local dimension invariance (\lk{definition.11.1.11}{Definition\nobreakspace 11.1.11\null }), $\dim L_{D'}=\dim_x(X_D)-\dim V'-1\leq\dim_x(X_D)-1$.
Hence $\varphi|_{X_D\cap U_0}$ is the required basic chart of $X_D$ at $x$, completing the induction.
Since every $x\in X_D$ has $\dim_x X<\infty$, we conclude that $X_D\in\PLStrat$ (\lk{definition.11.2.26}{Definition\nobreakspace 11.2.26\null }).
\end{proof}

\begin{lemma}[Stratum preimages]
\label{lem:conpl-stratum-preimage}
Let $(f,\phi)\colon(E\xrightarrow{s_E}P)\to(B\xrightarrow{s_B}Q)$ be a morphism in $\PLStrat$, and let $S=s_B^{-1}(q)$ be a stratum of $B$.
Then $f^{-1}(S)$ is a locally polyhedral subset of $E$, and $E|_{f^{-1}(S)}\in\PLStrat$ with strata $\{E_p:p\in\phi^{-1}(q)\}$ and induced frontier poset $\phi^{-1}(q)\subseteq P$.
\end{lemma}
\begin{proof}[prf:conpl-stratum-preimage]
Both $D_{\leq}=\phi^{-1}(Q_{\leq q})$ and $D_{<}=\phi^{-1}(Q_{<q})$ are downward closed in $P$, and $f^{-1}(S)=E_{D_{\leq}}\setminus E_{D_{<}}$.
By \lk{lemma.11.2.41}{Lemma\nobreakspace 11.2.41\null }, $E_{D_{\leq}}\in\PLStrat$ is a closed subpolyhedron of $E$ in which $E_{D_{<}}$ is closed.
Hence $f^{-1}(S)$ is open in $E_{D_{\leq}}$ and therefore locally polyhedral in $E$ (\lk{definition.11.1.18}{Definition\nobreakspace 11.1.18\null }).
By \lk{lemma.11.2.36}{Lemma\nobreakspace 11.2.36\null }, $(E_{D_{\leq}})|_{f^{-1}(S)}\in\PLStrat$.
Since each $E_p$ is connected and lies either inside or disjoint from $f^{-1}(S)$, the induced strata are $\{E_p:p\in\phi^{-1}(q)\}$ with frontier poset $\phi^{-1}(q)$.
\end{proof}

\begin{definition}[Component-refined pullbacks]
\label{def:conpl-component-pullback}
Let $E$ and $C$ be partitioned polyhedra (\lk{definition.11.2.1}{Definition\nobreakspace 11.2.1\null }), let $B$ be a polyhedron, and let $p\colon E\to B$ and $u\colon C\to B$ be PL maps.
Equip the polyhedral fibre product $E\times_B C$ with its closed-subpolyhedron PL structure in $E\times C$ (\lk{definition.11.1.25}{Definition\nobreakspace 11.1.25\null }), and partition it into the connected components of the nonempty intersections $(E_a\times C_b)\cap(E\times_B C)$ as $E_a$ and $C_b$ range over the pieces of $E$ and $C$.
Denote this partitioned polyhedron with the projection $E\times_B C\to C$ by $u^*E$.
\end{definition}

\begin{definition}[Cone charts over a base]
\label{def:sp-cone-chart-over-base}
Let $X$ and $B$ be polyhedra, let $V\subseteq B$ be open, let $W\subseteq X\times V$ be a partitioned open subset, and let $L$ be a compact polyhedron partitioned into connected pieces.
A \emph{cone chart} of $W$ over $V$ with link $L$ is a PL homeomorphism
\[
  \psi\colon V\times\Cone(L)\xrightarrow{\;\cong\;}W,
  \qquad
  \psi(v,\nu)=\bigl(\psi_{\mathrm{sp}}(v,\nu),v\bigr),
\]
over $V$ such that the sets $\psi(V_0\times T)$, as $V_0$ ranges over the connected components of $V$ and $T$ over the pieces of $\Cone(L)$ (\lk{definition.11.2.15}{Definition\nobreakspace 11.2.15\null }), are the connected components of the pieces of $W$.
\end{definition}

\begin{lemma}[Substitution in a cone chart]
\label{lem:sp-chart-substitution}
Let $X,B,B'$ be polyhedra, let $V\subseteq B$ be open, and let $\psi\colon V\times\Cone(L)\xrightarrow{\cong}W$ be a cone chart of a partitioned open subset $W\subseteq X\times V$ over $V$ with link $L$ (\lk{definition.11.2.44}{Definition\nobreakspace 11.2.44\null }).
Let $u\colon B'\to B$ be a PL map, put $V'=u^{-1}(V)\subseteq B'$ and $W'=\{(x,b')\in X\times V':(x,u(b'))\in W\}$, and give $W'$ the partition pulled back along $\id_X\times u\colon W'\to W$.
Then for every connected component $V'_0$ of $V'$, the map
\[
  \psi'\colon V'_0\times\Cone(L)\xrightarrow{\;\cong\;}W'\cap(X\times V'_0),
  \qquad
  \psi'(b',\nu)=\bigl(\psi_{\mathrm{sp}}(u(b'),\nu),b'\bigr),
\]
is a cone chart of $W'\cap(X\times V'_0)$ over $V'_0$ with link $L$.
\end{lemma}
\begin{proof}[prf:sp-chart-substitution]
Because polyhedra are locally connected, each connected component $V'_0$ of the open subset $V'\subseteq B'$ is open in $B'$ and maps under $u$ into a single connected component $V_0$ of $V$.
The map $u$ restricts to a PL map $V'_0\to V$, and $\id_X\times u$ to a PL map $W'\cap(X\times V'_0)\to W$ (\lk{definition.11.1.16}{Definition\nobreakspace 11.1.16\null }, \lk{lemma.11.1.23}{Lemma\nobreakspace 11.1.23\null }, \lk{lemma.11.1.24}{Lemma\nobreakspace 11.1.24\null }).
Hence $\psi'$ and $(x,b')\mapsto(b',\pr_{\Cone(L)}\psi^{-1}(x,u(b')))$ are mutually inverse PL maps between $V'_0\times\Cone(L)$ and $W'\cap(X\times V'_0)$ over $V'_0$ (\lk{section*.1241}{Lemma\nobreakspace 11.1.13\null \nobreakspace\textup{{\textup  {(ii)}}\null }}, \lk{lemma.11.1.24}{Lemma\nobreakspace 11.1.24\null }).
Over $V_0$, each product piece $V_0\times T$ ($T$ a piece of $\Cone(L)$) maps via $\psi$ onto a connected component of some piece $P$ of $W$.
Every connected subset of $(\id_X\times u)^{-1}(P)\cap(W'\cap(X\times V'_0))$ therefore maps continuously into a single connected component $\psi(V_0\times T)$ of $P$.
The preimage of $\psi(V_0\times T)$ in $W'\cap(X\times V'_0)$ is the connected set $\psi'(V'_0\times T)$.
Hence the sets $\psi'(V'_0\times T)$, as $T$ ranges over the pieces of $\Cone(L)$, are the connected components of the pieces of the pulled-back partition on $W'\cap(X\times V'_0)$.
\end{proof}

\section{Tangent fans, Euclidean cancellation, and cone sections}\label{sec:labelled-links}

The main result of this section is \lk{lemma.11.3.9}{Lemma\nobreakspace 11.3.9\null }: if $Z$ is a partitioned polyhedron with connected pieces and $\R^d\times Z\in\PLStrat$, then $Z\in\PLStrat$.
Its proof passes through the labelled tangent quotients of \lk{theorem.11.3.6}{Theorem\nobreakspace 11.3.6\null }.

\subsection{Labelled tangent quotients and cancelling a Euclidean factor}\label{subsec:sp-tangent-quotients}

\begin{definition}[Finite fans]
\label{def:conpl-finite-fan}
A \emph{finite fan} in a finite-dimensional real vector space is a finite collection of closed convex polyhedral cones, possibly containing lines, closed under taking faces, such that every two of its cones meet in a common face.
Its \emph{support} is the union of its cones.
\end{definition}

\begin{definition}[Positive homogeneity]
\label{def:conpl-positive-homogeneity}
A map $F$ between fan supports is \emph{positively homogeneous} if, for every $t\geq0$ and every $v$ in its domain, $F(tv)=tF(v)$.
\end{definition}

\begin{lemma}[Tangent cones of a geometric complex]
\label{lem:sp-tangent-cones}
Let $K$ and $K'$ be finite geometric simplicial complexes in finite-dimensional real vector spaces $V$ and $V'$, let $\sigma\in K$ and $y\in\relint\sigma$, and put $C_\kappa=\R_{\geq0}(\kappa-y)$ for $\kappa\in K$ with $\kappa\supseteq\sigma$.
\begin{enumerate}[label=\textup{(\roman*)}]
  \item\ilb{item:sp-tangent-cones-form-finite-fan} The cones $C_\kappa$ ($\kappa\supseteq\sigma$) form a finite fan (\lk{definition.11.3.1}{Definition\nobreakspace 11.3.1\null }), and a vector $v\in V$ lies in $\bigcup_{\kappa\supseteq\sigma}C_\kappa$ if and only if $y+tv\in\abs{K}$ for arbitrarily small $t>0$.
  \item\ilb{item:sp-tangent-cones-affine-maps} Let $h\colon\abs{K}\to\abs{K'}$ be affine on every simplex $\kappa\supseteq\sigma$, with linear part $\operatorname{lin}(h|_\kappa)$, and let $h(y)\in\relint\sigma'$ for $\sigma'\in K'$.
  Then $\operatorname{lin}(h|_{\kappa_1})$ and $\operatorname{lin}(h|_{\kappa_2})$ agree on $C_{\kappa_1}\cap C_{\kappa_2}$, and $\operatorname{lin}(h|_\kappa)(C_\kappa)\subseteq\bigcup_{\kappa'\supseteq\sigma'}\R_{\geq0}(\kappa'-h(y))$.
\end{enumerate}
\end{lemma}
\begin{proof}[prf:sp-tangent-cones]
A simplex $\kappa\in K$ contains $y$ if and only if $\kappa\supseteq\sigma$, since $\kappa\cap\sigma$ is a face of $\sigma$.

\emph{Assertion~\lk{section*.1309}{\textup{{\textup  {(i)}}\null }}.}
Fix $\kappa\supseteq\sigma$, let $\ell_i$ be the barycentric coordinates of $\kappa$ on its affine hull, and let $D_\kappa$ be the direction space of that hull.
Since $y\in\relint\sigma$, $\ell_i(y)>0$ exactly for the vertices $i$ of $\sigma$.
For $v\in D_\kappa$ and $t>0$, $\ell_i(y+tv)=\ell_i(y)+t\,d\ell_i(v)$.
Hence
\[
  C_\kappa=\{v\in D_\kappa:d\ell_i(v)\geq0\text{ for every vertex }i\notin\sigma\},
\]
and $v\in C_\kappa$ if and only if $y+tv\in\kappa$ for all sufficiently small $t>0$.
Thus $C_\kappa$ is a closed convex polyhedral cone.
Its faces are cut out by the equations $d\ell_i(v)=0$ for the vertices $i$ in a set $J$ of vertices of $\kappa$ not in $\sigma$, and they are the cones $C_{\kappa_J}$ over the faces $\kappa_J\supseteq\sigma$ of $\kappa$ opposite to $J$.
For $\kappa_1,\kappa_2\supseteq\sigma$, a vector $v$ lies in $C_{\kappa_1}\cap C_{\kappa_2}$ if and only if $y+tv\in\kappa_1\cap\kappa_2$ for small $t>0$, that is, $v\in C_{\kappa_1\cap\kappa_2}$, a common face.
Hence the cones $C_\kappa$ form a finite fan.
If $y+t_jv\in\abs{K}$ for a sequence $t_j>0$ tending to $0$, one of the finitely many simplices of $K$ contains infinitely many $y+t_jv$, hence contains $y$ and $\sigma$, and $v=t_j^{-1}\bigl((y+t_jv)-y\bigr)$ lies in its cone.
The converse is the segment criterion above.

\emph{Assertion~\lk{section*.1310}{\textup{{\textup  {(ii)}}\null }}.}
On $C_{\kappa_1}\cap C_{\kappa_2}=C_{\kappa_1\cap\kappa_2}$, both $\operatorname{lin}(h|_{\kappa_1})$ and $\operatorname{lin}(h|_{\kappa_2})$ restrict to the linear part of $h|_{\kappa_1\cap\kappa_2}$.
For $v\in C_\kappa$ and small $t>0$, $h(y)+t\operatorname{lin}(h|_\kappa)(v)=h(y+tv)\in\abs{K'}$.
By \lk{section*.1309}{\textup{{\textup  {(i)}}\null }} applied to $K'$ at $h(y)$, $\operatorname{lin}(h|_\kappa)(v)\in\bigcup_{\kappa'\supseteq\sigma'}\R_{\geq0}(\kappa'-h(y))$.
\end{proof}

\begin{definition}[Labelled tangent fans]
\label{def:sp-tangent-fans}
Let $K$ be a finite geometric simplicial complex in a finite-dimensional real vector space $V$ realizing a labelled polyhedron with distinguished closed subpolyhedra, with which $K$ is compatible (\lk{definition.11.2.7}{Definition\nobreakspace 11.2.7\null }), let $\sigma\in K$, and let $y\in\relint\sigma$.
By \lk{section*.1309}{Lemma\nobreakspace 11.3.3\null \nobreakspace\textup{{\textup  {(i)}}\null }}, the tangent cones $\R_{\geq0}(\kappa-y)$ ($\kappa\in K$, $\kappa\supseteq\sigma$) form a finite fan (\lk{definition.11.3.1}{Definition\nobreakspace 11.3.1\null }).
Define the \emph{tangent fan support} and the \emph{direction space} of the affine hull of $\sigma$ by
\[
  T_y\abs{K}=\bigcup_{\kappa\supseteq\sigma}\R_{\geq0}(\kappa-y),
  \qquad
  \vec\sigma=\operatorname{span}(\sigma-y).
\]
Give each relative cone interior $\relint\bigl(\R_{\geq0}(\kappa-y)\bigr)$ the label of $\relint\kappa$; the cones over simplices lying in a distinguished subcomplex form the corresponding \emph{distinguished subfan}.
Write $T_y\abs{K}/\vec\sigma$ for the image of $T_y\abs{K}$ in $V/\vec\sigma$.
\end{definition}

\begin{definition}[Tangent maps]
\label{def:sp-tangent-map}
In the setting of \lk{definition.11.3.4}{Definition\nobreakspace 11.3.4\null }, let $K'$ be a finite geometric simplicial complex in a finite-dimensional real vector space $V'$ and let $h\colon\abs{K}\to\abs{K'}$ be affine on every simplex $\kappa\in K$ containing $y$.
By \lk{section*.1310}{Lemma\nobreakspace 11.3.3\null \nobreakspace\textup{{\textup  {(ii)}}\null }}, the restrictions of the linear parts $\operatorname{lin}(h|_\kappa)$ to the cones $\R_{\geq0}(\kappa-y)$ agree on overlaps and take values in $T_{h(y)}\abs{K'}$.
The \emph{tangent map} $T_y h\colon T_y\abs{K}\to T_{h(y)}\abs{K'}$ is the positively homogeneous map (\lk{definition.11.3.2}{Definition\nobreakspace 11.3.2\null }) equal to $\operatorname{lin}(h|_\kappa)$ on each $\R_{\geq0}(\kappa-y)$.
\end{definition}

\begin{theorem}[Labelled tangent quotients]
\label{thm:labelled-tangent-quotients}
Let $h\colon(X,a)\to(X',a')$ be a PL isomorphism of labelled polyhedral germs preserving labels and distinguished closed subpolyhedra (\lk{definition.11.2.8}{Definition\nobreakspace 11.2.8\null }, \lk{definition.11.2.9}{Definition\nobreakspace 11.2.9\null }), and let $N\subseteq X$ and $N'\subseteq X'$ be locally polyhedral $d$-manifolds with $h(N)=N'$ and interior points $a\in N$, $a'\in N'$.
Let $K$ and $K'$ be finite geometric simplicial complexes in finite-dimensional real vector spaces $V$ and $V'$ that realize neighbourhoods of $a$ in $X$ and of $a'$ in $X'$, are compatible with the label maps and distinguished subpolyhedra, and have $N\cap\abs{K}$ and $N'\cap\abs{K'}$ as subcomplexes.
Suppose that $h$ is represented by a simplicial map $h\colon\abs{K}\to\abs{K'}$ that restricts to a PL isomorphism $U\xrightarrow{\cong}U'$ between open neighbourhoods $U\subseteq\operatorname{int}_X\abs{K}$ of $a$ and $U'\subseteq\operatorname{int}_{X'}\abs{K'}$ of $a'$, preserving labels and distinguished subpolyhedra, with $h(N\cap U)=N'\cap U'$.
Then, for every $d$-simplex $\sigma\subseteq N$ of $K$ and every $y\in U\cap\relint\sigma$, the tangent map $T_y h$ (\lk{definition.11.3.5}{Definition\nobreakspace 11.3.5\null }) descends to a positively homogeneous PL isomorphism
\[
  \overline{T_y h}\colon T_y\abs{K}/\vec\sigma\xrightarrow{\;\cong\;}T_{h(y)}\abs{K'}/\overrightarrow{h(\sigma)}
\]
preserving labels and distinguished subfans (\lk{definition.11.3.4}{Definition\nobreakspace 11.3.4\null }).
Moreover, such points $y$ exist in every neighbourhood of $a$.
\end{theorem}
\begin{proof}[prf:labelled-tangent-quotients]
Let $\sigma\subseteq N$ be a $d$-simplex of $K$, let $y\in U\cap\relint\sigma$, and put $y'=h(y)$, $\sigma'=h(\sigma)$, and $H=T_y h$.
Write $C_\kappa=\R_{\geq0}(\kappa-y)$ for $\kappa\in K$ with $\kappa\supseteq\sigma$, and $C_{\kappa'}=\R_{\geq0}(\kappa'-y')$ for $\kappa'\in K'$ with $\kappa'\supseteq\sigma'$.

\emph{Step~1: $\kappa\mapsto h(\kappa)$ is a bijection from the simplices $\kappa\supseteq\sigma$ of $K$ onto the simplices $\kappa'\supseteq\sigma'$ of $K'$, and $H$ restricts to linear isomorphisms $C_\kappa\xrightarrow{\cong}C_{h(\kappa)}$ preserving labels and distinguished subfans.}
If $v,w\in T_y\abs{K}$ satisfy $H(v)=H(w)$, then $h(y+tv)=y'+tH(v)=h(y+tw)$ for all small $t>0$, so $v=w$ because $h|_U$ is injective.
Hence $H$ is injective.
Let $\kappa\supseteq\sigma$.
The map $h$ is affine on $\kappa$ and injective near $y$, so it maps $\kappa$ isomorphically onto a simplex $h(\kappa)\supseteq\sigma'$, and $H$ maps $C_\kappa$ isomorphically onto $C_{h(\kappa)}$.
Since $H$ is injective, $h(\kappa_1)\neq h(\kappa_2)$ for $\kappa_1\neq\kappa_2$.

Let $\kappa'\supseteq\sigma'$ be a simplex of $K'$, and choose points $x'_j\in U'\cap\relint\kappa'$ tending to $y'$.
The points $(h|_U)^{-1}(x'_j)$ tend to $y$, and infinitely many of them lie in the relative interior of one simplex $\kappa\in K$.
Then $y\in\kappa$, so $\kappa\supseteq\sigma$, and $h(\kappa)=\kappa'$ because $h$ maps $\relint\kappa$ onto $\relint h(\kappa)$.
Finally, $\relint\kappa$ meets $U$ for every $\kappa\supseteq\sigma$, so $\kappa$ and $h(\kappa)$ have the same label and lie in corresponding distinguished subcomplexes.

\emph{Step~2: the quotient cones form finite fans.}
Let $q\colon V\to V/\vec\sigma$ be the quotient projection.
For every simplex $\kappa\in K$ containing $\sigma$, we have $C_\kappa+\vec\sigma=C_\kappa$.
Consequently, for all $\kappa_1,\kappa_2\supseteq\sigma$, we have $q(C_{\kappa_1})\cap q(C_{\kappa_2})=q(C_{\kappa_1}\cap C_{\kappa_2})$.
Every linear functional on $V$ supporting a face of $C_\kappa$ vanishes on $\vec\sigma$ because both $e$ and $-e$ belong to $C_\kappa$ for every $e\in\vec\sigma$; hence the faces of $q(C_\kappa)$ are the images $q(F)$ of the faces $F$ of $C_\kappa$.
By the barycentric description of $C_\kappa$ in \lk{lemma.11.3.3}{Lemma\nobreakspace 11.3.3\null }, $\vec\sigma$ is the full lineality space of $C_\kappa$; choosing a linear complement to $\vec\sigma$ identifies $C_\kappa$ with the product of $\vec\sigma$ and a pointed cone, yielding $q(\relint C_\kappa)=\relint q(C_\kappa)$.
Thus the cones $q(C_\kappa)$ ($\kappa\supseteq\sigma$) form a finite fan on $T_y\abs{K}/\vec\sigma$, and the labels on relative interiors and distinguished subfans descend without conflict.
The same holds for $T_{y'}\abs{K'}/\vec\sigma'$.

\emph{Step~3: $H$ descends to the quotient fans.}
The affine restrictions of $h$ to the simplices containing $\sigma$ share the linear restriction $J=\operatorname{lin}(h|_\sigma)\colon\vec\sigma\xrightarrow{\cong}\vec\sigma'$, which is a linear isomorphism by Step~1.
By Step~1, $H\colon T_y\abs{K}\to T_{y'}\abs{K'}$ is a positively homogeneous PL isomorphism, linear on the cones $C_\kappa$ with inverse linear on the cones $C_{h(\kappa)}$.
It satisfies $H(v+e)=H(v)+J(e)$ for all $v\in T_y\abs{K}$ and $e\in\vec\sigma$, and $H^{-1}(w+e')=H^{-1}(w)+J^{-1}(e')$ for all $w\in T_{y'}\abs{K'}$ and $e'\in\vec\sigma'$.
Therefore $H$ and $H^{-1}$ descend to mutually inverse positively homogeneous PL isomorphisms of the quotient fans preserving labels and distinguished subfans, and the first of them is $\overline{T_y h}$.

\emph{Step~4: such points $y$ exist in every neighbourhood of $a$.}
Since $U\subseteq\operatorname{int}_X\abs{K}$ is open in $X$, $N\cap U$ is open in both $N$ and $N\cap\abs{K}$, so every point $x\in N\cap U$ satisfies $\dim_x(N\cap\abs{K})=\dim_x(N\cap U)=\dim_x N=d$ (\lk{convention.11.1.34}{Convention\nobreakspace 11.1.34\null }, \lk{definition.11.1.11}{Definition\nobreakspace 11.1.11\null }, \lk{definition.11.1.16}{Definition\nobreakspace 11.1.16\null }).
Therefore, if $x\in N\cap U$ lies in $\relint\tau$ for a simplex $\tau\subseteq N$ of $K$, some $d$-simplex $\sigma\subseteq N$ of $K$ contains $x$ and hence contains $\tau$ as a face.
Thus every point of $N\cap U$ lies in a closed $d$-simplex $\sigma\subseteq N$ of $K$.
Since $U$ is open in $X$ and every simplex $\sigma$ has dense relative interior $\relint\sigma$, the union of the sets $U\cap\relint\sigma$ over all $d$-simplices $\sigma\subseteq N$ of $K$ is dense in $N\cap U$, hence meets every neighbourhood of $a\in N\cap U$.
\end{proof}

\begin{definition}[Labelled basic charts]
\label{def:conpl-local-component-chart}
Let $x$ be a point of a labelled polyhedron $X$ (\lk{definition.11.2.6}{Definition\nobreakspace 11.2.6\null }), or let $X$ be a labelled polyhedral germ at $x$ (\lk{definition.11.2.9}{Definition\nobreakspace 11.2.9\null }).
A \emph{labelled basic chart} of $X$ at $x$ is a basic chart of $X$ at $x$, for the partition of $X$ into its label loci (\lk{definition.11.2.25}{Definition\nobreakspace 11.2.25\null }), whose link is a compact object of $\PLStrat$.
\end{definition}

\begin{corollary}[Basic charts descend along Euclidean factors]
\label{cor:pl-toolbox-local-euclidean-reflection}
Let $Z$ be a labelled polyhedral germ at $z$ with label map $\lambda$ and a finite local triangulation compatible with $\lambda$ (\lk{definition.11.2.6}{Definition\nobreakspace 11.2.6\null }, \lk{definition.11.2.9}{Definition\nobreakspace 11.2.9\null }), and label $\R^d\times Z$ by $(u,w)\mapsto\lambda(w)$.
If $\R^d\times Z$ admits a labelled basic chart at $(0,z)$ (\lk{definition.11.3.7}{Definition\nobreakspace 11.3.7\null }), then $Z$ admits a labelled basic chart at $z$.
\end{corollary}
\begin{proof}[prf:pl-toolbox-local-euclidean-reflection]
If $d=0$, there is nothing to prove.
Assume $d\geq1$, and let $\varphi\colon U\xrightarrow{\cong}V\subseteq M\times\Cone(L)$ be a labelled basic chart of $\R^d\times Z$ at $(0,z)$ with $m=\dim M$, $L\in\PLStrat$ compact, and $\varphi(0,z)=(0,0)$.
Write $\Lambda$ for the label set of $\lambda$, $\lambda_0=\lambda(z)$, and $Z_\alpha=\lambda^{-1}(\alpha)$ for $\alpha\in\Lambda$.
Realize a finite local triangulation $T$ of $Z$ compatible with $\lambda$ in a finite-dimensional real vector space $E$, with $z$ as a vertex (\lk{proposition.A.11.8}{Proposition\nobreakspace A.11.8\null }), and form $\Cone(L)$ with a finite triangulation $K_L$ of $L$ compatible with its strata and with vertex set $S$ (\lk{lemma.11.2.16}{Lemma\nobreakspace 11.2.16\null }).

\emph{Step~1a: the radial label function $\alpha\colon Q_L\to\Lambda\setminus\{\lambda_0\}$.}
By \lk{section*.1292}{Lemma\nobreakspace 11.2.30\null \nobreakspace\textup{{\textup  {(i)}}\null }}, $\varphi$ restricts to a shrunk basic chart $\varphi|_{U_0}\colon U_0\xrightarrow{\cong}N=V'\times\Cone_{<\varepsilon}(L)$ at $(0,z)$ with $\varepsilon\leq1$ and $U_0\subseteq\R^d\times\abs{T}$.
By \lk{section*.1294}{Lemma\nobreakspace 11.2.30\null \nobreakspace\textup{{\textup  {(iii)}}\null }}, $(\R^d\times Z_{\lambda_0})\cap U_0=\varphi^{-1}(V'\times\{0\})$, and for every $\gamma\neq\lambda_0$ the connected components of $(\R^d\times Z_\gamma)\cap U_0$ are finitely many sets $\varphi^{-1}(V'\times(0,\varepsilon)L_q)$ with $q\in Q_L$.
Hence each radial piece $V'\times(0,\varepsilon)L_q$ ($q\in Q_L$) maps under $\varphi^{-1}$ into a unique label locus $\R^d\times Z_{\alpha(q)}$ with $\alpha(q)\in\Lambda\setminus\{\lambda_0\}$.

\emph{Step~1b: same-label link strata are pairwise separated.}
For distinct $q,q'\in Q_L$ with $\alpha(q)=\alpha(q')$, the sets $\varphi^{-1}(V'\times(0,\varepsilon)L_q)$ and $\varphi^{-1}(V'\times(0,\varepsilon)L_{q'})$ are distinct closed connected components of $(\R^d\times Z_{\alpha(q)})\cap U_0$.
Hence $\overline{L_q}\cap L_{q'}=L_q\cap\overline{L_{q'}}=\varnothing$.

\emph{Step~2: $\varphi|_{U_0}$ is a simplicial isomorphism of geometric triangulations.}
Define the label map $\mu\colon M\times\Cone(L)\to\Lambda$ by $\mu(M\times\{0\})=\lambda_0$ and $\mu(M\times(0,\infty)L_q)=\alpha(q)$ for every $q\in Q_L$.
Then $\mu\circ\varphi|_{U_0}$ is the source label map on $U_0$.
Subdivide $\R$ and $[0,\infty)$ at the integers, and triangulate $\R^d\times\abs{T}\subseteq\R^d\times E$ and $M\times\Cone_{\leq1}(L)\subseteq\R^m\times\R^S$ by subdividing prisms without new vertices (\lk{lemma.11.1.21}{Lemma\nobreakspace 11.1.21\null }, \lk{construction.11.1.31}{Construction\nobreakspace 11.1.31\null }).
These geometric triangulations are compatible with the labels (\lk{lemma.11.2.13}{Lemma\nobreakspace 11.2.13\null }), have $(0,z)$ and $(0,0)$ as vertices, and contain as subcomplexes the axis $\R^d\times\{z\}$ and, when $\partial M\neq\varnothing$, the boundary $\partial M\times\Cone_{\leq1}(L)$.

Triangulate the open subsets $U_0$ and $N$ by affine simplices contained in simplices of these triangulations (\lk{section*.1244}{Lemma\nobreakspace 11.1.15\null \nobreakspace\textup{{\textup  {(i)}}\null }}).
By \lk{lemma.11.1.14}{Lemma\nobreakspace 11.1.14\null }, the triangulation of $U_0$ has a refinement $K_U$ on each of whose simplices $\varphi$ is affine into a simplex of the triangulation of $N$.
Since $\varphi|_{U_0}$ is a homeomorphism, the images of the simplices of $K_U$ form a triangulation $K_N$ of $N$, and $\varphi\colon K_U\to K_N$ is a simplicial isomorphism.
The relative interior of each simplex of $K_U$ or $K_N$ lies in the relative interior of a single simplex of the first two triangulations (\lk{lemma.11.2.13}{Lemma\nobreakspace 11.2.13\null }).
Hence $K_U$ and $K_N$ are compatible with the labels, contain the intersections of $U_0$ and $N$ with the axis and the boundary as subcomplexes, and have $(0,z)$ and $(0,0)$ as vertices.

\emph{Step~3: the tangent quotient of $M\times\Cone(L)$ at $\varphi(u,z)$ is $M'\times\Cone(L)$ with $M'=\R^{m-d}$ or $\R^{m-d-1}\times[0,\infty)$.}
Apply \lk{theorem.11.3.6}{Theorem\nobreakspace 11.3.6\null } to $\varphi$ on the closed stars $K$ of $(0,z)$ in $K_U$ and $K'$ of $(0,0)$ in $K_N$, which are finite, with the open stars as the neighbourhoods $U$ and $U'$.
Take as manifolds the open subset $A=U_0\cap(\R^d\times\{z\})$ of the axis and its image $\varphi(A)\subseteq V'\times\{0\}$.
When $\partial M\neq\varnothing$, take $N\cap(\partial M\times\Cone(L))$ and its preimage in $U_0$ as distinguished closed subpolyhedra.
The theorem yields a $d$-simplex $\sigma\subseteq\R^d\times\{z\}$ of $K$ and a point $y=(u,z)\in\relint\sigma$ in the open star.
Put $\sigma'=\varphi(\sigma)$ and $y'=\varphi(y)=(b,0)\in\relint\sigma'$.
Since tangent directions are detected by short segments (\lk{section*.1309}{Lemma\nobreakspace 11.3.3\null \nobreakspace\textup{{\textup  {(i)}}\null }}), we have
\[
  T_y\abs{K}=\R^d\times T_z\abs{T},
  \qquad
  T_{y'}\abs{K'}=T_bM\times\Cone(L).
\]
The label of a direction $v$ at $y$ or $y'$ is the label of $y+tv$ or $y'+tv$ for small $t>0$.
The source tangent quotient is $T_y\abs{K}/\vec\sigma=T_z\abs{T}$, because $\vec\sigma=\R^d\times\{0\}$.
\begin{enumerate}[label=\textup{(\alph*)}]
  \item If $y'\in\operatorname{int}M\times\{0\}$, then $\vec\sigma'\subseteq\R^m\times\{0\}$, so $d\leq m$ and the target tangent quotient is $M'\times\Cone(L)$ with $M'=\R^m/\vec\sigma'\cong\R^{m-d}$.
  \item If $M=\R^{m-1}\times[0,\infty)$ ($m\geq1$) and $y'\in\partial M\times\Cone(L)$, then the distinguished subcomplex $\partial M\times\Cone(L)$ meets $\relint\sigma'$ and therefore contains $\sigma'$.
  Since $\sigma'\subseteq M\times\{0\}$, it follows that $\sigma'\subseteq\partial M\times\{0\}$, so $\vec\sigma'\subseteq\R^{m-1}\times\{0\}\times\{0\}$ and $d\leq m-1$.
  Hence the target tangent quotient is $M'\times\Cone(L)$ with
  \[
    M'=(\R^{m-1}/\vec\sigma')\times[0,\infty)\cong\R^{m-d-1}\times[0,\infty).
  \]
\end{enumerate}

In both cases, the target tangent quotient has the label $\lambda_0$ on $M'\times\{0\}$ and $\alpha(q)$ on $M'\times(0,\infty)L_q$, because $\mu$ depends only on the cone coordinate and is invariant under positive scaling.

\emph{Step~4: a labelled basic chart of $Z$ at $z$.}
Since $z$ is a vertex of $T$, every $w\in Z$ near $z$ lies in a simplex of $T$ containing $z$, and $z+t(w-z)$ has the label of $w$ for $0<t\leq1$.
Hence $w\mapsto w-z$ is a label-preserving PL homeomorphism from a neighbourhood of $z$ in $Z$ onto a neighbourhood of $0$ in $T_z\abs{T}$.
Therefore $w\mapsto\overline{T_y\varphi}(w-z)$ is a label-preserving PL homeomorphism from an open neighbourhood of $z$ in $Z$ onto an open neighbourhood of $(0,0)$ in $M'\times\Cone(L)$.
Since $L$ is compact, the latter contains a product neighbourhood $V'_1\times\Cone_{<\varepsilon_1}(L)$, where $V'_1\subseteq M'$ is a connected open box around $0$ and $\varepsilon_1>0$, and we restrict to its preimage.
Since $V'_1$ is connected, $\alpha(q)\neq\lambda_0$ for every $q\in Q_L$ (Step~1a), and same-label strata of $L$ are pairwise separated (Step~1b), the local components of the label loci in $V'_1\times\Cone_{<\varepsilon_1}(L)$ are $V'_1\times\{0\}$ and the sets $V'_1\times(0,\varepsilon_1)L_q$ ($q\in Q_L$).
Transporting back to $Z$ therefore yields a labelled basic chart of $Z$ at $z$.
\end{proof}

\begin{lemma}[Cancelling a Euclidean factor]
\label{lem:euclidean-factor-reflection}
Let $(Z,\mathcal P)$ be a partitioned polyhedron (\lk{definition.11.2.1}{Definition\nobreakspace 11.2.1\null }) with connected pieces, and let $d\geq0$.
If $(\R^d\times Z,\R^d\times\mathcal P)\in\PLStrat$ with the product PL structure (\lk{definition.11.1.22}{Definition\nobreakspace 11.1.22\null }), then $(Z,\mathcal P)\in\PLStrat$.
\end{lemma}
For one piece, compare cancellation of suspensions of polyhedral pairs in \cite[{Lemma~9, p.~423}]{Aki69}. For intrinsic filtrations, compare \cite[{Lemma~2.10.17, p.~68}]{Fri20}.
\begin{proof}[prf:euclidean-factor-reflection]
\emph{Step~1: $(Z,\mathcal P)\in\plStrat$.}
For every subset $C\subseteq Z$, we have $\overline{\R^d\times C}=\R^d\times\overline{C}$.
Hence $\mathcal P$ inherits the frontier condition (\lk{section*.1271}{Definition\nobreakspace 11.2.10\null \nobreakspace\textup{{\textup  {(iii)}}\null }}), and intersecting with $Z_0=\{0\}\times Z$ preserves local closedness and local finiteness.
Restricting a common refinement of a triangulation of $\R^d\times Z$ compatible with $\R^d\times\mathcal P$ and a prism triangulation containing $Z_0$ (\lk{section*.1240}{Lemma\nobreakspace 11.1.13\null \nobreakspace\textup{{\textup  {(i)}}\null }}, \lk{lemma.11.1.21}{Lemma\nobreakspace 11.1.21\null }) shows that $(Z,\mathcal P)\in\plStrat$ (\lk{definition.11.2.11}{Definition\nobreakspace 11.2.11\null }).

\emph{Step~2: $(Z,\mathcal P)\in\PLStrat$.}
Let $x\in Z$.
Applying \lk{corollary.11.3.8}{Corollary\nobreakspace 11.3.8\null } to a basic chart of $\R^d\times Z$ at $(0,x)$ yields a basic chart $U\xrightarrow{\cong}V\subseteq M\times\Cone(L)$ of $Z$ at $x$.
Since the pieces of $Z$ are connected and $\dim L=\dim_x Z-\dim M-1\leq\dim_x Z-1$ (\lk{definition.11.1.11}{Definition\nobreakspace 11.1.11\null }), we conclude that $(Z,\mathcal P)\in\PLStrat$ (\lk{definition.11.2.26}{Definition\nobreakspace 11.2.26\null }).
\end{proof}

\begin{corollary}[Cancelling a manifold factor]
\label{cor:manifold-factor-reflection}
Let $X\in\PLStrat$, let $M$ be a connected PL $d$-manifold with boundary, and let $F\subseteq X$ be a closed subpolyhedron.
If $\Lambda\colon F\times M\xrightarrow{\cong}X$ is a PL homeomorphism with $\Lambda((S\cap F)\times M)=S$ for every stratum $S$ of $X$, then $F\in\PLStrat$ (with strata $S\cap F$) and $\Lambda$ is a stratified PL isomorphism.
\end{corollary}
\begin{proof}[prf:manifold-factor-reflection]
If $X=\varnothing$, then $F=\varnothing$ and both assertions hold.
Assume $X\neq\varnothing$, so $F$ and $M$ are nonempty.
For every stratum $S$ of $X$, the set $\Lambda^{-1}(S)=(S\cap F)\times M$ is nonempty and connected, so its projection $S\cap F$ is nonempty and connected.
Hence $\mathcal P=\{S\cap F:S\text{ a stratum of }X\}$ is a partition of $F$ into connected pieces.

Choose an open box $U$ in the interior of a chart of $M$ (\lk{convention.11.1.34}{Convention\nobreakspace 11.1.34\null }), so that $U\simeq_{\PL}\R^d$.
The map $\Lambda$ restricts to a PL isomorphism from $F\times U$ onto an open subset $O\subseteq X$, and $X|_O\in\PLStrat$ by \lk{lemma.11.2.36}{Lemma\nobreakspace 11.2.36\null }.
The strata of $X|_O$ are the connected sets $S\cap O=\Lambda((S\cap F)\times U)$.
Since $\PLStrat$ is replete in $\plStrat$ (\lk{corollary.11.2.32}{Corollary\nobreakspace 11.2.32\null }), transporting this stratification to $\R^d\times F$ gives $(\R^d\times F,\R^d\times\mathcal P)\in\PLStrat$.
By \lk{lemma.11.3.9}{Lemma\nobreakspace 11.3.9\null }, $(F,\mathcal P)\in\PLStrat$.
Since $\Lambda$ maps the product pieces $(S\cap F)\times M$ onto the strata $S$, repleteness gives $F\times M\in\PLStrat$, and $\Lambda$ is a stratified PL isomorphism.
\end{proof}

\subsection{Local recognition and cone sections}\label{sec:sp-local-recognition}

\begin{lemma}[Recognition from labelled basic charts]
\label{lem:pl-toolbox-component-recognition}
Let $X$ be a labelled polyhedron (\lk{definition.11.2.6}{Definition\nobreakspace 11.2.6\null }).
If every point of $X$ admits a labelled basic chart (\lk{definition.11.3.7}{Definition\nobreakspace 11.3.7\null }), then the component partition of $X$ with its frontier order belongs to $\PLStrat$.
\end{lemma}
\begin{proof}[prf:pl-toolbox-component-recognition]
We check the three conditions of \lk{definition.11.2.26}{Definition\nobreakspace 11.2.26\null } for the component partition of $(X,\lambda)$.
First, every piece of the component partition is connected by \lk{definition.11.2.6}{Definition\nobreakspace 11.2.6\null }.
Second, in every triangulation $(K,t)$ of $X$ compatible with $\lambda$, each relative simplex interior $t(\relint\Delta^\sigma)$ is connected and lies in one label locus, hence in one global connected component; thus $(K,t)$ is compatible with the component partition.
Third, by \lk{lemma.11.2.3}{Lemma\nobreakspace 11.2.3\null } with $W=X$, the local components of the component partition in every open subset $U\subseteq X$ coincide with the local components of the label loci in $U$.
Hence every assumed labelled basic chart $U\xrightarrow{\cong}V\subseteq M\times\Cone(L)$ at $x\in X$ is a basic chart for the component partition, and its compact link $L\in\PLStrat$ satisfies $\dim L=\dim_x X-\dim M-1\leq\dim_x X-1$ (\lk{definition.11.1.11}{Definition\nobreakspace 11.1.11\null }).
Therefore $X\in\PLStrat$, with its frontier order by \lk{corollary.11.2.32}{Corollary\nobreakspace 11.2.32\null }.
\end{proof}

\begin{lemma}[Finite fanwise linearity of positively homogeneous PL functions]
\label{lem:sp-homogeneous-fan-linearity}
Let $N$ be the support of a finite fan (\lk{definition.11.3.1}{Definition\nobreakspace 11.3.1\null }) in a finite-dimensional real vector space $V$, and let $\rho\colon N\to\R_{\geq0}$ be a positively homogeneous (\lk{definition.11.3.2}{Definition\nobreakspace 11.3.2\null }) PL function.
Then there exists a finite fan on $N$ refining the given fan on whose cones $\rho$ is linear.
If $\rho^{-1}(0)=\{0\}$, then for every finite fan $\Sigma$ on $N$ on whose cones $\rho$ is linear, the nonempty sections $C\cap\rho^{-1}(1)$ ($C\in\Sigma$) form a finite complex of compact convex cells with union $\rho^{-1}(1)$.
\end{lemma}
\begin{proof}[prf:sp-homogeneous-fan-linearity]
If $N=\varnothing$, the empty fan suffices.
Assume $N\neq\varnothing$, so $0\in N$.
In linear coordinates on $V\cong\R^r$, the nonempty intersections of the cones of the given fan with the unit grid cubes $\prod_{i=1}^r[a_i,a_i+1]$ ($a\in\Z^r$) form, with their faces, a locally finite complex of compact convex cells (\lk{proposition.A.11.5}{Proposition\nobreakspace A.11.5\null }).
Subdividing it without new vertices under a global total vertex order (\lk{proposition.A.11.13}{Proposition\nobreakspace A.11.13\null }) gives a geometric triangulation of $N\subseteq V$ by Euclidean affine simplices.
Composing $\rho$ with $\id_{\R_{\geq0}}$ into the standard linear triangulation of $\R_{\geq0}$ (\lk{section*.1241}{Lemma\nobreakspace 11.1.13\null \nobreakspace\textup{{\textup  {(ii)}}\null }}) yields a triangulation of $N$ on which $\rho$ is simplexwise affine into $\R_{\geq0}$; take a common refinement $(K,t)$ of this triangulation and the geometric triangulation above (\lk{section*.1240}{Lemma\nobreakspace 11.1.13\null \nobreakspace\textup{{\textup  {(i)}}\null }}), so every simplex of $K$ is an affine simplex in $V$ on which $\rho$ is affine.
Let $\sigma_0\in K$ be the carrier simplex of $0\in N$; by \lk{lemma.11.1.5}{Lemma\nobreakspace 11.1.5\null }, the closed star of $\sigma_0$ in $K$ is a finite geometric simplicial complex realizing a compact neighbourhood of $0$ in $N$.
Refining this finite complex so that $\{0\}$ is a subcomplex (\lk{proposition.A.11.8}{Proposition\nobreakspace A.11.8\null }) yields a finite geometric simplicial complex $K_0\subseteq V$ realizing a compact neighbourhood of $0$ in $N$ on whose simplices $\rho$ is affine and in which $0$ is a vertex.
For each simplex $\kappa\in K_0$ containing $0$, the affine restriction $\rho|_\kappa$ has constant term $\rho(0)=0$, hence agrees with a linear functional $\ell_\kappa$ on the affine span of $\kappa$.
For every $v\in C_\kappa=\R_{\geq0}\kappa$, we have $tv\in\kappa$ for all sufficiently small $t>0$, so positive homogeneity gives $\rho(v)=t^{-1}\rho(tv)=\ell_\kappa(v)$.
By \lk{section*.1309}{Lemma\nobreakspace 11.3.3\null \nobreakspace\textup{{\textup  {(i)}}\null }}, the cones $C_\kappa$ ($\kappa\in K_0$, $0\in\kappa$) form a finite fan; since $\abs{K_0}$ contains a neighbourhood of $0$ in $N$, every $v\in N$ satisfies $tv\in\abs{K_0}$ for small $t>0$, so these cones cover $N$.
Taking all intersections $C\cap D$ of cones $C$ of this fan with cones $D$ of the given fan yields a finite fan refining the given fan on whose cones $\rho$ is linear: each $C\cap D$ is a closed convex polyhedral cone cut out by the combined finite system of linear inequalities defining $C$ and $D$, every face of $C\cap D$ turns a subset of these inequalities into equalities and is therefore an intersection of faces of $C$ and $D$, and $(C\cap D)\cap(C'\cap D')=(C\cap C')\cap(D\cap D')$ is a common face.

Suppose now that $\rho^{-1}(0)=\{0\}$, and let $\Sigma$ be a finite fan on $N$ on whose cones $\rho$ is linear.
If $N\subseteq\{0\}$, all sections are empty.
Otherwise, $\rho$ has a minimum $m>0$ on the compact set $\{v\in N:\norm{v}_\infty=1\}$, so $\norm{v}_\infty\leq1/m$ for every $v\in\rho^{-1}(1)$ by positive homogeneity.
Hence every nonempty section $C\cap\rho^{-1}(1)$ is cut out of the cube $\{\norm{v}_\infty\leq2/m\}$ by the affine equation $\rho=1$ and the finitely many linear inequalities defining $C$, and is a compact convex cell (\lk{proposition.A.11.5}{Proposition\nobreakspace A.11.5\null }).
Its faces are the nonempty sections of the faces of $C$, so two sections that meet do so in the section of a common face.
\end{proof}

\begin{lemma}[Sections of finite labelled cones]
\label{lem:toolbox-cone-section}
Let $d\geq0$, let $N$ be the support of a finite fan (\lk{definition.11.3.1}{Definition\nobreakspace 11.3.1\null }) in a finite-dimensional real vector space $V$, and let $\lambda$ be a label map on $N$ constant on the relative interiors of the cones of the fan.
Suppose that, for every $z\in N\setminus\{0\}$, $\R^d\times N$ admits a labelled basic chart at $(0,z)$ (\lk{definition.11.3.7}{Definition\nobreakspace 11.3.7\null }).
Let $\rho\colon N\to\R_{\geq0}$ be a positively homogeneous (\lk{definition.11.3.2}{Definition\nobreakspace 11.3.2\null }) PL function satisfying $\rho^{-1}(0)=\{0\}$, and set $L=\rho^{-1}(1)$.
Then:
\begin{enumerate}[label=\textup{(\roman*)}]
  \item\ilb{item:toolbox-cone-section-link} $L$ with its component partition is a compact object of $\PLStrat$;
  \item\ilb{item:toolbox-cone-section-cone-iso} for every finite geometric triangulation $K_L$ of $L\subseteq V$ subdividing the level-one sections of a refined linearity fan for $\rho$ (\lk{lemma.11.3.12}{Lemma\nobreakspace 11.3.12\null }), with vertex set $S\subseteq L$, the map $c_\rho\colon\Cone(K_L)\to N$ given on coordinates $(t_s)_{s\in S}$ by $c_\rho(t)=\sum_{s\in S}t_s s$ is a PL isomorphism; if $\{0\}$ is a label locus of $\lambda$, then $c_\rho$ maps the cone partition of $\Cone(L)$ (\lk{definition.11.2.15}{Definition\nobreakspace 11.2.15\null }) onto the component partition of $(N,\lambda)$.
\end{enumerate}
\end{lemma}
\begin{proof}[prf:toolbox-cone-section]
If $N=\{0\}$, then $L=\varnothing\in\PLStrat$ and $c_\rho=\id_{\{0\}}$.
Assume $N\neq\{0\}$.
By \lk{lemma.11.3.12}{Lemma\nobreakspace 11.3.12\null }, refine the given fan to a finite fan $\Sigma$ on $N$ on whose cones $\rho$ is linear.
Its nonempty sections $C\cap\rho^{-1}(1)$ ($C\in\Sigma$) form a finite complex of compact convex cells with union $L$.
Hence $L$ is compact and admits a finite geometric triangulation $K_L$ subdividing them (\lk{proposition.A.11.7}{Proposition\nobreakspace A.11.7\null }), with vertex set $S\subseteq L$.

On each orthant face $\R_{\geq0}^\tau$ ($\varnothing\neq\tau\in K_L$), the map $c_\rho(t)=\sum_{s\in\tau}t_s s$ is linear into the linearity cone $C\in\Sigma$ containing $\Delta^\tau$ and satisfies $\rho(c_\rho(t))=\sum_{s\in\tau}t_s=\rho_{K_L}(t)$.
By positive homogeneity of $\rho$ and $\rho^{-1}(0)=\{0\}$, every $v\in N\setminus\{0\}$ satisfies $v=\rho(v)\cdot(v/\rho(v))$ with $v/\rho(v)\in L$, so $c_\rho$ is a bijection with inverse linear on each cone $\R_{\geq0}\Delta^\tau$.
Hence $c_\rho\colon\Cone(K_L)\xrightarrow{\cong}N$ is a PL isomorphism (\lk{construction.11.1.31}{Construction\nobreakspace 11.1.31\null }, \lk{section*.1247}{Lemma\nobreakspace 11.1.17\null \nobreakspace\textup{{\textup  {(i)}}\null }}).
Away from $0$, $c_\rho$ preserves labels because the open cone over each $\relint\Delta^\tau$ lies in one relative cone interior of $\Sigma$.

By \lk{lemma.11.2.23}{Lemma\nobreakspace 11.2.23\null }, $\Cone(L)\setminus\{0\}$ is PL isomorphic to $\R\times L$ preserving these labels.
The hypothesis therefore supplies labelled basic charts on $\R^{d+1}\times L$ at $(0,z)$ for every $z\in L$.
By \lk{corollary.11.3.8}{Corollary\nobreakspace 11.3.8\null }, $L$ has labelled basic charts at every point.
By \lk{lemma.11.3.11}{Lemma\nobreakspace 11.3.11\null }, $L\in\PLStrat$, proving \lk{section*.1318}{\textup{{\textup  {(i)}}\null }}.
If $\{0\}$ is a label locus of $\lambda$, then $\{0\}$ is a piece of the component partition of $(N,\lambda)$, and the remaining components are the images under $c_\rho$ of the positive-ray sets $(0,\infty)L_q$ over the strata $L_q$ of $L$, proving \lk{section*.1319}{\textup{{\textup  {(ii)}}\null }}.
\end{proof}

\section{Products, simplices, and coarsening cylinders}\label{sec:sp-products-standard-simplices}

This section proves that $\PLStrat$ is closed under products and under joins of compact objects (\lk{proposition.11.4.3}{Proposition\nobreakspace 11.4.3\null }) and contains the standardly stratified simplices $\DSt{k}$ (\lk{lemma.11.4.7}{Lemma\nobreakspace 11.4.7\null }), face-stratified orthants (\lk{lemma.11.4.8}{Lemma\nobreakspace 11.4.8\null }), and coarsening cylinders (\lk{theorem.11.4.11}{Theorem\nobreakspace 11.4.11\null }).

\begin{definition}[Joins of partitioned polyhedra]
\label{def:conpl-join-partition}
Let $L$ and $N$ be compact partitioned polyhedra (\lk{definition.11.2.1}{Definition\nobreakspace 11.2.1\null }) with pieces $\{L_q\}$ and $\{N_r\}$, and choose finite triangulations $K_L,K_N$ on disjoint vertex sets.
If one factor is empty, the join partition is the given partition of the other factor (\lk{definition.11.1.27}{Definition\nobreakspace 11.1.27\null }).
For nonempty factors, write points of $L*N=\abs{K_L*K_N}$ (\lk{definition.11.1.27}{Definition\nobreakspace 11.1.27\null }) as $(1-s)x+sy$ ($x\in L$, $y\in N$, $s\in[0,1]$). The \emph{join partition} of $L*N$ consists of the endpoint pieces $L_q$ ($s=0$), the endpoint pieces $N_r$ ($s=1$), and the mixed pieces
\[
  L_q*^\circ N_r=\bigl\{(1-s)x+sy:x\in L_q,\ y\in N_r,\ s\in(0,1)\bigr\}.
\]
\end{definition}

\begin{construction}[Cone--join splitting]
\label{con:conpl-cone-join-splitting}
Let $L$ and $N$ be compact polyhedra with finite triangulations $K_L,K_N$ on disjoint vertex sets $S_L,S_N$.
The \emph{cone--join splitting} is the coordinate identification
\[
  \operatorname{spl}\colon\Cone(K_L)\times\Cone(K_N)\longrightarrow\Cone(K_L*K_N),
  \qquad
  (a,b)\longmapsto(a,b)\in\R_{\geq0}^{S_L\sqcup S_N}.
\]
\end{construction}

\begin{proposition}[Products and joins of conically-PL spaces]
\label{prop:pl-toolbox-conical-products}
\leavevmode
\begin{enumerate}[label=\textup{(\roman*)}]
  \item\ilb{item:pl-toolbox-conical-products-products} If $X,Y\in\PLStrat$, then $X\times Y\in\PLStrat$ with the product partition (\lk{definition.11.2.15}{Definition\nobreakspace 11.2.15\null }).
  \item\ilb{item:pl-toolbox-conical-products-joins} If $L,N\in\PLStrat$ are compact, then $L*N\in\PLStrat$ with the join partition (\lk{definition.11.4.1}{Definition\nobreakspace 11.4.1\null }), and $\operatorname{spl}\colon\Cone(L)\times\Cone(N)\to\Cone(L*N)$ (\lk{construction.11.4.2}{Construction\nobreakspace 11.4.2\null }) is a stratified PL isomorphism.
\end{enumerate}
\end{proposition}
On the level $\{\rho_{K_L}+\rho_{K_N}=1\}$, the splitting realizes the product formula for the links of the two apices \cite[{Exercise~2.24(3), p.~24}]{RS72}.
\begin{proof}[prf:pl-toolbox-conical-products]
\emph{Step~1: $\operatorname{spl}\colon\Cone(L)\times\Cone(N)\to\Cone(L*N)$ is a partition-preserving PL isomorphism for compact $L,N\in\PLStrat$.}
Let $K_L,K_N$ be finite triangulations of $L,N$ on disjoint vertex sets $S_L,S_N$.
The support of $(a,b)$ is the disjoint union of the supports of $a$ and $b$, so the linear identification $\R^{S_L}\times\R^{S_N}\to\R^{S_L\sqcup S_N}$ restricts to the bijection $\operatorname{spl}\colon\Cone(K_L)\times\Cone(K_N)\to\Cone(K_L*K_N)$ (\lk{definition.11.1.28}{Definition\nobreakspace 11.1.28\null }, \lk{definition.11.1.27}{Definition\nobreakspace 11.1.27\null }).
Both sides carry the Euclidean PL structures of these coordinates (\lk{construction.11.1.31}{Construction\nobreakspace 11.1.31\null }, \lk{definition.11.1.22}{Definition\nobreakspace 11.1.22\null }), so $\operatorname{spl}$ and its inverse are PL (\lk{proposition.A.11.2}{Proposition\nobreakspace A.11.2\null }).

For nonzero $a$ and $b$ with radii $u=\rho_{K_L}(a)$ and $v=\rho_{K_N}(b)$, we have
\[
  \operatorname{spl}(a,b)=(u+v)\Bigl((1-s)\frac{a}{u}+s\frac{b}{v}\Bigr),
  \qquad
  s=\frac{v}{u+v}.
\]
Hence $\operatorname{spl}(0,0)=0$ and, for all strata $L_q$ of $L$ and $N_r$ of $N$,
\begin{equations*}[rCl]
  \operatorname{spl}\bigl((0,\infty)L_q\times\{0\}\bigr) & = & (0,\infty)L_q,\\
  \operatorname{spl}\bigl(\{0\}\times(0,\infty)N_r\bigr) & = & (0,\infty)N_r,\\
  \operatorname{spl}\bigl((0,\infty)L_q\times(0,\infty)N_r\bigr) & = & (0,\infty)(L_q*^\circ N_r).
\end{equations*}
If $L$ or $N$ is empty, only the pieces over the other factor occur.
Hence $\operatorname{spl}$ is a partition-preserving PL isomorphism.

\emph{Step~2: if $L_1*L_2\in\PLStrat$, then $\varphi_1\times\varphi_2$ gives a basic chart of $X\times Y$ at $(x,y)$.}
Let $X,Y\in\PLStrat$ and $(x,y)\in X\times Y$.
Let $\varphi_1\colon U_1\xrightarrow{\cong}V_1\times\Cone_{<\varepsilon}(L_1)$ ($V_1\subseteq R_1$) and $\varphi_2\colon U_2\xrightarrow{\cong}V_2\times\Cone_{<\varepsilon}(L_2)$ ($V_2\subseteq R_2$) be shrunk basic charts of $X$ at $x$ and of $Y$ at $y$, where $R_1$ and $R_2$ are Euclidean or half-space models.
By \lk{section*.1293}{Lemma\nobreakspace 11.2.30\null \nobreakspace\textup{{\textup  {(ii)}}\null }}, they can be chosen with compact links $L_1,L_2\in\PLStrat$ satisfying $\dim L_1\leq\dim_xX-1$ and $\dim L_2\leq\dim_yY-1$.
Assume that $L_1*L_2\in\PLStrat$ for this choice.
Set $m=\dim R_1+\dim R_2$; by \lk{section*.1290}{Lemma\nobreakspace 11.2.28\null \nobreakspace\textup{{\textup  {(ii)}}\null }}, $R_1\times R_2$ is PL isomorphic, fixing $0$, to $\R^m$ or $\R^{m-1}\times[0,\infty)$.
By Step~1 and \lk{section*.1294}{Lemma\nobreakspace 11.2.30\null \nobreakspace\textup{{\textup  {(iii)}}\null }}, $\operatorname{spl}\bigl(\Cone_{<\varepsilon}(L_1)\times\Cone_{<\varepsilon}(L_2)\bigr)$ is an open neighbourhood of $0$ in $\Cone(L_1*L_2)$, and the local components of $\Cone(L_1*L_2)$ in it are the images under $\operatorname{spl}$ of $I_1\times I_2$ with $I_1\in\{\{0\},(0,\varepsilon)L_{1,q}\}$ and $I_2\in\{\{0\},(0,\varepsilon)L_{2,r}\}$.
The local components of $X\times Y$ in $U_1\times U_2$ are the products of the local components of $X$ in $U_1$ and of $Y$ in $U_2$.
Moreover, $\dim(L_1*L_2)=\dim L_1+\dim L_2+1\leq\dim_{(x,y)}(X\times Y)-1$, because $\dim_{(x,y)}(X\times Y)=\dim_xX+\dim_yY$ in a prism triangulation (\lk{definition.11.1.27}{Definition\nobreakspace 11.1.27\null }, \lk{lemma.11.1.21}{Lemma\nobreakspace 11.1.21\null }, \lk{definition.11.1.11}{Definition\nobreakspace 11.1.11\null }).
After permuting the middle factors and applying $\operatorname{spl}$, $\varphi_1\times\varphi_2$ yields a basic chart of $X\times Y$ at $(x,y)$ with link $L_1*L_2$.

\emph{Step~3: $L*N\in\PLStrat$ for all compact $L,N\in\PLStrat$.}
We prove this by induction on $k=\dim L+\dim N\geq-2$; when $L=\varnothing$ or $N=\varnothing$, $L*N$ is the other factor.
Assume $L,N\neq\varnothing$ ($k\geq0$) and that $L_1*L_2\in\PLStrat$ for all compact $L_1,L_2\in\PLStrat$ with $\dim L_1+\dim L_2<k$.
Choose finite triangulations $K_L,K_N$ of $L,N$ compatible with their strata, on disjoint vertex sets.

Let $(A,B)$ be $(L,N)$ or $(N,L)$.
We have $\Cone(B)\in\PLStrat$ by \lk{lemma.11.2.38}{Lemma\nobreakspace 11.2.38\null }.
For every $(x,b)\in A\times\Cone(B)$, the charts of Step~2 have compact links $L_1,L_2\in\PLStrat$ with $\dim L_1\leq\dim A-1$ and $\dim L_2\leq\dim_b\Cone(B)-1\leq\dim B$, so $\dim L_1+\dim L_2\leq k-1$ and hence $L_1*L_2\in\PLStrat$ by the induction hypothesis.
Since $A\times\Cone(B)\in\plStrat$ (\lk{corollary.11.2.32}{Corollary\nobreakspace 11.2.32\null }, \lk{lemma.11.2.19}{Lemma\nobreakspace 11.2.19\null }), Step~2 gives $A\times\Cone(B)\in\PLStrat$, and \lk{lemma.11.2.37}{Lemma\nobreakspace 11.2.37\null } gives $\R\times A\times\Cone(B)\in\PLStrat$.

The orthant faces $\R_{\geq0}^\sigma\times\R_{\geq0}^\tau$ over augmented faces $\sigma$ of $K_L$ and $\tau$ of $K_N$ (\lk{convention.11.1.26}{Convention\nobreakspace 11.1.26\null }) form a finite fan with support $\Cone(K_L)\times\Cone(K_N)$.
Label each point by its pair of cone strata; the label is constant on relative cone interiors, because $K_L$ and $K_N$ are compatible with the strata.
By \lk{section*.1281}{Lemma\nobreakspace 11.2.23\null \nobreakspace\textup{{\textup  {(ii)}}\null }}, the open subsets $(\Cone(L)\setminus\{0\})\times\Cone(N)\simeq_{\PL}\R\times L\times\Cone(N)$ and $\Cone(L)\times(\Cone(N)\setminus\{0\})\simeq_{\PL}\R\times N\times\Cone(L)$ supply labelled basic charts at every nonzero point.
By \lk{section*.1318}{Lemma\nobreakspace 11.3.13\null \nobreakspace\textup{{\textup  {(i)}}\null }} with $d=0$ and $\rho=\rho_{K_L}+\rho_{K_N}$, the level-one section $\rho^{-1}(1)=\abs{K_L*K_N}$ with its component partition belongs to $\PLStrat$.
By Step~1, its label loci are the pieces of the join partition (\lk{definition.11.4.1}{Definition\nobreakspace 11.4.1\null }).
They are connected, since $L_q*^\circ N_r$ is the image of $L_q\times N_r\times(0,1)$, so the component partition is the join partition.

It remains to compare with the join formed from other finite triangulations $J_L,J_N$ of $L,N$.
After passing to finite common refinements, we may assume that one pair refines the other (\lk{section*.1240}{Lemma\nobreakspace 11.1.13\null \nobreakspace\textup{{\textup  {(i)}}\null }}, \lk{lemma.11.1.12}{Lemma\nobreakspace 11.1.12\null }).
The product of the two isomorphisms of \lk{lemma.11.2.16}{Lemma\nobreakspace 11.2.16\null } preserves the cone partitions and $\rho$, so by Step~1 it restricts to a PL isomorphism between the two joins that preserves the join partitions.
Hence $L*N\in\PLStrat$ for every choice (\lk{corollary.11.2.32}{Corollary\nobreakspace 11.2.32\null }).
This completes the induction.

\emph{Step~4: $X\times Y\in\PLStrat$ and $\operatorname{spl}$ is a stratified PL isomorphism.}
For $X,Y\in\PLStrat$, we have $X\times Y\in\plStrat$ (\lk{corollary.11.2.32}{Corollary\nobreakspace 11.2.32\null }, \lk{lemma.11.2.19}{Lemma\nobreakspace 11.2.19\null }), and Steps~2--3 supply a basic chart at every point (\lk{definition.11.2.26}{Definition\nobreakspace 11.2.26\null }), proving \lk{section*.1321}{\textup{{\textup  {(i)}}\null }}.
For compact $L,N\in\PLStrat$, both sides of Step~1 lie in $\PLStrat$ (\lk{lemma.11.2.38}{Lemma\nobreakspace 11.2.38\null }).
Hence $\operatorname{spl}$ is a stratified PL isomorphism, proving \lk{section*.1322}{\textup{{\textup  {(ii)}}\null }}.
\end{proof}

\begin{definition}[Standardly stratified simplices]
\label{def:conpl-standard-simplex}
For $k\geq0$ and $t\in\Delta^k$, put $\max(t)=\max\{i\in[k]:t_i>0\}$.
The \emph{standardly stratified $k$-simplex} is
\[
  \DSt{k}=(\Delta^k\xrightarrow{\max}[k]),
  \qquad
  \Row_j^k=\{t\in\Delta^k:t_j>0,\ t_i=0\text{ for }i>j\}
  \qquad(0\leq j\leq k),
\]
where $\Row_j^k$ is its $j$th \emph{row}.
Every monotone map $\alpha\colon[\ell]\to[k]$ induces the affine map $\abs{\alpha}\colon\Delta^\ell\to\Delta^k$, $\abs{\alpha}(t)_i=\sum_{\alpha(a)=i}t_a$.
\end{definition}

\begin{convention}[Simplices with one stratum]
\label{conv:conpl-one-piece-simplex}
Unless written $\DSt{k}$ (\lk{definition.11.4.4}{Definition\nobreakspace 11.4.4\null }), the simplex $\Delta^m$ is equipped with the trivial partition $\{\Delta^m\}$ (\lk{definition.11.2.1}{Definition\nobreakspace 11.2.1\null }).
\end{convention}

\begin{definition}[Face-stratified orthants]
\label{def:conpl-face-orthant}
For a finite set $J$, the \emph{face-stratified orthant} $[0,\infty)^J$ is partitioned into its open faces $\{x\in[0,\infty)^J:\supp(x)=I\}$ ($I\subseteq J$, with $[0,\infty)^\varnothing=\{0\}$).
\end{definition}

\begin{lemma}[$\DSt{k}$ is conically-PL]
\label{lem:conpl-standard-simplex-conical}
For every $k\geq0$, $\DSt{k}\in\PLStrat$ and each row $\Row_j^k$ ($0\leq j\leq k$) is a connected PL $j$-manifold with boundary.
Moreover, for $k\geq1$, the affine map
\[
  \kappa_k\colon\Cone_{\leq1}(\DSt{k-1})=\Bigl\{w\in[0,1]^k:\sum_{i=1}^k w_i\leq1\Bigr\}\longrightarrow\DSt{k},
  \qquad
  \kappa_k(w)=\Bigl(1-\sum_{i=1}^k w_i,\,w_1,\ldots,w_k\Bigr),
\]
is a stratified PL isomorphism with $\kappa_k(\{0\})=\Row_0^k=\{e_0\}$ and $\kappa_k\bigl((0,1]\Row_{j-1}^{k-1}\bigr)=\Row_j^k$ for $1\leq j\leq k$.
\end{lemma}
\begin{proof}[prf:conpl-standard-simplex-conical]
We have $\DSt{0}=\Delta^0\in\PLStrat$ ($M=\R^0$, $L=\varnothing$).
Inductively for $k\geq1$, the homogeneous unit cone of $\Delta^{k-1}$ (\lk{definition.11.1.28}{Definition\nobreakspace 11.1.28\null }) is $\{w\in[0,1]^k:\sum_{i=1}^k w_i\leq1\}$.
The affine bijection $\kappa_k$ satisfies $\kappa_k(0)=e_0$, and for every nonzero $w$ the largest positive coordinate index of $\kappa_k(w)$ is $1+\max\bigl(w/\sum_{i=1}^k w_i\bigr)$, so $\kappa_k\bigl((0,1]\Row_{j-1}^{k-1}\bigr)=\Row_j^k$ for $1\leq j\leq k$.
Since $\Cone_{\leq1}(\DSt{k-1})\in\PLStrat$ (\lk{lemma.11.2.38}{Lemma\nobreakspace 11.2.38\null }), we obtain $\DSt{k}\in\PLStrat$.

For all $0\leq j\leq k$, the row $\Row_j^k$ is a connected PL manifold with boundary of pure dimension (\lk{section*.1296}{Proposition\nobreakspace 11.2.31\null \nobreakspace\textup{{\textup  {(i)}}\null }}).
Its dimension is $j$, because the relative interior of the face spanned by $e_0,\ldots,e_j$ is the nonempty open subset $\{t_0,\ldots,t_j>0\}$ of $\Row_j^k$.
\end{proof}

\begin{lemma}[Face-stratified orthants and simplices are conically-PL]
\label{lem:conpl-face-orthant-conical}
For every finite set $J$:
\begin{enumerate}[label=\textup{(\roman*)}]
  \item\ilb{item:conpl-face-orthant-conical-orthant} the face-stratified orthant $[0,\infty)^J$ (\lk{definition.11.4.6}{Definition\nobreakspace 11.4.6\null }) belongs to $\PLStrat$;
  \item\ilb{item:conpl-face-orthant-conical-simplex} if $J\neq\varnothing$, then $\Delta^J$ with its face stratification (\lk{construction.11.1.4}{Construction\nobreakspace 11.1.4\null }) belongs to $\PLStrat$, and the coordinate identification $\Cone(\Delta^J)\xrightarrow{\cong}[0,\infty)^J$ is a stratified PL isomorphism;
  \item\ilb{item:conpl-face-orthant-conical-boundary} if $J\neq\varnothing$, then $\partial([0,\infty)^J)=[0,\infty)^J\setminus(0,\infty)^J\in\PLStrat$.
\end{enumerate}
\end{lemma}
The face partition of $\Delta^J$ consists of the connected components of the successive differences in the skeletal filtration of \cite[{Lemma~2.5.17, p.~43}]{Fri20}.
\begin{proof}[prf:conpl-face-orthant-conical]
When $J=\varnothing$, $[0,\infty)^\varnothing=\{0\}=\Cone(\varnothing)\in\PLStrat$ (\lk{lemma.11.2.38}{Lemma\nobreakspace 11.2.38\null }).
For $J\neq\varnothing$, each $\Cone(\{j\})=[0,\infty)$ has strata $\{0\}$ and $(0,\infty)$ and belongs to $\PLStrat$ (\lk{lemma.11.2.38}{Lemma\nobreakspace 11.2.38\null }).
Induction on $\abs{J}$ via \lk{section*.1322}{Proposition\nobreakspace 11.4.3\null \nobreakspace\textup{{\textup  {(ii)}}\null }} shows that the iterated join $*_{j\in J}\{j\}=\Delta^J$ (with its face stratification) belongs to $\PLStrat$, and that the iterated cone--join splitting identifies $\prod_{j\in J}\Cone(\{j\})=[0,\infty)^J$ with $\Cone(\Delta^J)$ in $\PLStrat$; this proves \lk{section*.1325}{\textup{{\textup  {(i)}}\null }} and \lk{section*.1326}{\textup{{\textup  {(ii)}}\null }}.
The boundary $\partial([0,\infty)^J)$ is the union of the strata indexed by the downward-closed subset $\{I\subsetneq J\}\subseteq2^J$, hence belongs to $\PLStrat$ by \lk{lemma.11.2.41}{Lemma\nobreakspace 11.2.41\null }, proving \lk{section*.1327}{\textup{{\textup  {(iii)}}\null }}.
\end{proof}

\begin{lemma}[Ordinal maps of standard simplices]
\label{lem:conpl-ordinal-maps}
Let $\alpha\colon[\ell]\to[k]$ and $\beta\colon[k]\to[m]$ be monotone maps.
Then $\max\circ\abs{\alpha}=\alpha\circ\max$ on $\Delta^\ell$, $\abs{\id_{[k]}}=\id_{\Delta^k}$, and $\abs{\beta\circ\alpha}=\abs{\beta}\circ\abs{\alpha}$ (\lk{definition.11.4.4}{Definition\nobreakspace 11.4.4\null }).
Hence $\abs{\alpha}$ is a morphism $\DSt{\ell}\to\DSt{k}$ in $\PLStrat$ and a PL map $\Delta^\ell\to\Delta^k$ (\lk{convention.11.4.5}{Convention\nobreakspace 11.4.5\null }).
\end{lemma}
\begin{proof}[prf:conpl-ordinal-maps]
Let $t\in\Delta^\ell$ and $i\in[k]$.
Since all coordinates are nonnegative, $\abs{\alpha}(t)_i>0$ if and only if $t_a>0$ for some $a\in\alpha^{-1}(i)$.
Hence
\[
  \max\abs{\alpha}(t)=\max\{\alpha(a):t_a>0\}=\alpha\bigl(\max\{a:t_a>0\}\bigr)=\alpha(\max t),
\]
where the middle equality holds because $\alpha$ is monotone.
Moreover, for every $s\in\Delta^k$ and every $i\in[k]$, $\abs{\id_{[k]}}(s)_i=s_i$, and for every $j\in[m]$,
\[
  \bigl(\abs{\beta}(\abs{\alpha}(t))\bigr)_j=\sum_{\beta(i)=j}\sum_{\alpha(a)=i}t_a=\sum_{\beta(\alpha(a))=j}t_a=\abs{\beta\circ\alpha}(t)_j.
\]
The affine map $\abs{\alpha}$ is PL (\lk{definition.11.1.7}{Definition\nobreakspace 11.1.7\null }), and the first equation shows that, for every $j\in[\ell]$, $\abs{\alpha}(\Row_j^\ell)\subseteq\Row_{\alpha(j)}^k$.
Since $\DSt{\ell},\DSt{k}\in\PLStrat$ (\lk{lemma.11.4.7}{Lemma\nobreakspace 11.4.7\null }), $\abs{\alpha}$ is a stratified PL map (\lk{definition.11.2.26}{Definition\nobreakspace 11.2.26\null }).
\end{proof}

\begin{definition}[Coarsening cylinder]
\label{def:conpl-coarsening-cylinder}
Let $X$ be a finite-dimensional polyhedron equipped with two objects $A=(X\to Q_A)$ and $B=(X\to Q_B)$ of $\PLStrat$, with partitions $\mathcal P_A$ and $\mathcal P_B$ into strata (\lk{definition.11.2.26}{Definition\nobreakspace 11.2.26\null }, \lk{corollary.11.2.32}{Corollary\nobreakspace 11.2.32\null }).
We call $B$ a \emph{coarsening} of $A$ if $\mathcal P_B=(\mathcal P_A/{\sim})^{\mathrm{cc}}$ for some equivalence relation $\sim$ on $\mathcal P_A$ (\lk{definition.11.2.4}{Definition\nobreakspace 11.2.4\null }), and write $A\to B$ for the underlying identity map $\id_X$.
Define the poset $Q_A\star_{A\to B}Q_B$ to be $Q_A\amalg Q_B$ equipped with the partial orders of $Q_A$ and $Q_B$ and, for $\alpha\in Q_A$ and $\beta\in Q_B$,
\[
  \alpha<\beta
  \quad\Longleftrightarrow\quad
  A_\alpha\subseteq\overline{B_\beta}.
\]
A \emph{cylinder interval} is an interval $J=[0,c)$ with $0<c\leq\infty$ or $J=[0,c]$ with $0<c<\infty$.
For a cylinder interval $J$, the \emph{coarsening cylinder} $\Cyl_J(A\to B)$ is the product polyhedron $X\times J$ (\lk{definition.11.1.22}{Definition\nobreakspace 11.1.22\null }) partitioned into the sets
\[
  A_\alpha\times\{0\}\quad (\alpha\in Q_A),
  \qquad
  B_\beta\times(J\setminus\{0\})\quad (\beta\in Q_B).
\]
Abbreviate $\Cyl(A\to B)=\Cyl_{[0,1]}(A\to B)$.
\end{definition}

\begin{theorem}[Conicality of coarsening cylinders]
\label{thm:conpl-coarsening-conical}
Let $A\to B$ be a coarsening on a finite-dimensional polyhedron $X$ and let $J$ be a cylinder interval (\lk{definition.11.4.10}{Definition\nobreakspace 11.4.10\null }).
Then $A\to B$ is a morphism in $\PLStrat$, and $\Cyl_J(A\to B)\in\PLStrat$ with frontier poset $Q_A\star_{A\to B}Q_B$.
Moreover, the projection $\Cyl_J(A\to B)\to J$ is a morphism in $\PLStrat$, where $J$ is stratified by $\{0\}<J\setminus\{0\}$.
\end{theorem}
The coarsening cylinder over $[0,1]$ is the conically PL analogue of the open cylinder of a refinement \cite[{Definition~6.6.10}]{AFR18b}.
For its projection to $J$, compare \cite[{Observation~6.6.11}]{AFR18b}.
\begin{proof}[prf:conpl-coarsening-conical]
\emph{Step~0: $\Cyl_J(A\to B)\in\plStrat$ with frontier poset $Q_A\star_{A\to B}Q_B$.}
Because each stratum $A_\alpha$ is connected, it lies in a single connected component of its $\sim$-class, hence in a single stratum of $B$; thus $A\to B$ is a morphism in $\PLStrat$ (\lk{definition.11.2.26}{Definition\nobreakspace 11.2.26\null }) and every stratum $B_\beta$ is a union of strata of $A$.
Every triangulation $K_X$ of $X$ compatible with $A$ has each relative simplex interior in one stratum of $A$, hence of $B$, so $K_X$ is compatible with $B$ (\lk{lemma.11.2.12}{Lemma\nobreakspace 11.2.12\null }).
Each piece $A_\alpha\times\{0\}$ and $B_\beta\times(J\setminus\{0\})$ is nonempty, connected as a product of connected spaces, and locally closed as a product of locally closed subsets.
Every point $(x,s)\in X\times J$ has a product neighbourhood $U_x\times U_s$ meeting only finitely many strata of $A$ and of $B$, so the pieces form a locally finite family.
For all $\alpha\in Q_A$ and $\beta\in Q_B$, the closure $\overline{B_\beta\times(J\setminus\{0\})}=\overline{B_\beta}\times J$ meets $A_\alpha\times\{0\}$ if and only if $A_\alpha\subseteq\overline{B_\beta}$, because the stratum of $B$ containing $A_\alpha$ lies in $\overline{B_\beta}$ by the frontier axiom for $B$; meanwhile $\overline{A_\alpha\times\{0\}}=\overline{A_\alpha}\times\{0\}$ meets no piece over $J\setminus\{0\}$.
Hence the pieces form a topological stratification with frontier poset $Q_A\star_{A\to B}Q_B$ (\lk{definition.11.2.10}{Definition\nobreakspace 11.2.10\null }, \lk{corollary.11.2.32}{Corollary\nobreakspace 11.2.32\null }).
Choose a strictly increasing sequence $0=c_0<c_1<\cdots$ in $J$ with $\sup_m c_m=c$, terminating at $c$ when $J=[0,c]$.
Subdividing the cells $\Delta^\sigma\times\{c_m\}$ and $\Delta^\sigma\times[c_m,c_{m+1}]$ ($\sigma\in K_X$) without new vertices under a global total vertex order (\lk{proposition.A.11.13}{Proposition\nobreakspace A.11.13\null }, \lk{definition.11.1.22}{Definition\nobreakspace 11.1.22\null }) gives a triangulation compatible with $\Cyl_J(A\to B)$ by \lk{lemma.11.2.12}{Lemma\nobreakspace 11.2.12\null }.
Hence $\Cyl_J(A\to B)\in\plStrat$.

We prove by induction on $n=\dim X\geq-1$ that, for every coarsening $A\to B$ on a polyhedron $X$ with $\dim X\leq n$ and every cylinder interval $J$, $\Cyl_J(A\to B)\in\PLStrat$.
The base case $n=-1$ ($X=\varnothing$) is vacuous (\lk{definition.11.2.26}{Definition\nobreakspace 11.2.26\null }).
Assume $n\geq0$ and that the claim holds below $n$, and let $\dim X\leq n$.
On $X\times(J\setminus\{0\})$, $\Cyl_J(A\to B)$ restricts to $B\times(J\setminus\{0\})\in\PLStrat$ (\lk{lemma.11.2.37}{Lemma\nobreakspace 11.2.37\null }), which supplies basic charts at every point with positive second coordinate (\lk{lemma.11.2.3}{Lemma\nobreakspace 11.2.3\null }).

\emph{Step~1: the labelled fan $N=\Cone(L)\times[0,\infty)$.}
Fix $\alpha\in Q_A$ and $x\in A_\alpha$.
By \lk{section*.1293}{Lemma\nobreakspace 11.2.30\null \nobreakspace\textup{{\textup  {(ii)}}\null }} and \lk{corollary.11.2.33}{Corollary\nobreakspace 11.2.33\null }, choose a shrunk basic chart with inverse $\psi\colon V\times\Cone_{<\varepsilon}(L)\xrightarrow{\cong}A|_U$ onto an open neighbourhood $U\ni x$ with $\psi(0,0)=x$, where $V\subseteq M$ ($M=\R^d$ or $\R^{d-1}\times[0,\infty)$) is a connected open box around $0$, and $L\in\PLStrat$ is compact with $\dim L\leq\dim_x X-1<n$ and finite triangulation $K$ compatible with its strata (\lk{lemma.11.1.12}{Lemma\nobreakspace 11.1.12\null }).
Since $V$ is connected, the finitely many strata of $B|_U\in\PLStrat$ (\lk{lemma.11.2.36}{Lemma\nobreakspace 11.2.36\null }) have the form $\psi(V\times T_{<\varepsilon})$, where $T_{<\varepsilon}\subseteq\Cone_{<\varepsilon}(L)$ is a connected union of pieces of $\Cone_{<\varepsilon}(L)$ (\lk{definition.11.2.15}{Definition\nobreakspace 11.2.15\null }).
Multiplication by $m>0$ fixes $0$, preserves $z/\rho_K(z)$ for $z\neq0$, and multiplies $\rho_K$ by $m$.
Hence each $T_{<\varepsilon}$ extends radially to the scale-invariant set $T=\bigcup_{m\geq1}mT_{<\varepsilon}\subseteq\Cone(L)$, which is connected as an increasing union of connected sets and satisfies $T\cap\Cone_{<r}(L)=(r/\varepsilon)T_{<\varepsilon}$ for every $r>0$.
Write $\mathcal T$ for the finite set of these subsets $T$.
Adjoining a vertex $p\notin K$ (with $K*p=\{p\}$ when $L=\varnothing$), the space $N=\Cone(K)\times[0,\infty)=\Cone(K*p)$ is the support of a finite fan with radial function $\rho'(v,t)=\rho_K(v)+t$ (\lk{definition.11.1.28}{Definition\nobreakspace 11.1.28\null }, \lk{definition.11.3.1}{Definition\nobreakspace 11.3.1\null }, \lk{proposition.11.4.3}{Proposition\nobreakspace 11.4.3\null }).
Label $N$ by the map $\lambda\colon N\to\{\bot\}\amalg Q_L\amalg\mathcal T$ given by
\[
  \lambda(v,t)=
  \left\{\begin{equations*}[l'l][t]
    \bot, & (v,t)=(0,0),\\
    q, & v\in(0,\infty)L_q,\ t=0\quad(q\in Q_L),\\
    T, & v\in T,\ t>0\quad(T\in\mathcal T).
  \end{equations*}\right.
\]
This label map is constant on the relative interiors of the cones of $N$, because $K$ is compatible with the strata of $L$, and $\{(0,0)\}$ is a separate label locus.

\emph{Step~2: the link coarsening $L\to\bar L$ in $\PLStrat$.}
Pick an open cube $V'\subseteq\operatorname{int}(M)\cap V$ (with $V'=\{0\}$ if $d=0$) and a PL isomorphism $\theta\colon\R^d\xrightarrow{\cong}V'$, and set $W_B=\psi(V'\times\Cone_{<\varepsilon}(L))$ and $W_B^*=W_B\setminus\psi(V'\times\{0\})$.
Both sets are open in $X$, so $B|_{W_B}$ and $B|_{W_B^*}$ belong to $\PLStrat$ (\lk{lemma.11.2.36}{Lemma\nobreakspace 11.2.36\null }).
The strata of $B|_{W_B}$ are the connected sets $\psi(V'\times T_{<\varepsilon})$ for $T\in\mathcal T$ (\lk{lemma.11.2.3}{Lemma\nobreakspace 11.2.3\null }).

When $L=\varnothing$, set $\bar L=\varnothing\in\PLStrat$.
When $L\neq\varnothing$, let $\bar L$ be the polyhedron $L$ partitioned into the connected components $C$ of the nonempty sets $T\cap L$ ($T\in\mathcal T$).
Since $T_{<\varepsilon}\setminus\{0\}=(0,\varepsilon)(T\cap L)$, the strata of $B|_{W_B^*}$ are the sets $\psi(V'\times(0,\varepsilon)C)$.
Let $\beta\colon\R^{d+1}\times\bar L\to B|_{W_B^*}$ be the composite of $\theta\times(\operatorname{split}_{<\varepsilon}^{\R})^{-1}$ (\lk{lemma.11.2.23}{Lemma\nobreakspace 11.2.23\null }) with $\psi$.
Then $\beta$ is a PL isomorphism mapping $\R^{d+1}\times C$ onto $\psi(V'\times(0,\varepsilon)C)$ for every piece $C$ of $\bar L$.
Pulling back the frontier order and a compatible triangulation along $\beta$ makes $\beta$ an isomorphism in $\plStrat$ (\lk{lemma.11.1.14}{Lemma\nobreakspace 11.1.14\null }).
Hence $\R^{d+1}\times\bar L\in\PLStrat$ by repleteness (\lk{corollary.11.2.32}{Corollary\nobreakspace 11.2.32\null }), and $\bar L\in\PLStrat$ by \lk{lemma.11.3.9}{Lemma\nobreakspace 11.3.9\null }.
Moreover, $L\to\bar L$ is a coarsening (\lk{definition.11.4.10}{Definition\nobreakspace 11.4.10\null }): every stratum $L_q$ of $L$ is connected and contained in $T\cap L$ for a unique $T\in\mathcal T$, hence lies in a unique connected component $C$ of $T\cap L$, so the strata of $\bar L$ are the pieces of $(\mathcal P_L/{\sim})^{\mathrm{cc}}$ for the equivalence relation identifying strata of $L$ contained in the same $T\in\mathcal T$.

\emph{Step~3: $\mathcal L'=\rho'^{-1}(1)\in\PLStrat$ and $c_{\rho'}\colon\Cone(\mathcal L')\xrightarrow{\cong}N$.}
Let $(v,t)\in N\setminus\{(0,0)\}$; we exhibit a labelled basic chart of $(\R^d\times N,\lambda)$ at $(0,v,t)$ (\lk{definition.11.3.7}{Definition\nobreakspace 11.3.7\null }).
It suffices to identify the component partition of an open neighbourhood of $(0,v,t)$ with an object of $\PLStrat$, because this partition and the labels have the same local components (\lk{lemma.11.2.3}{Lemma\nobreakspace 11.2.3\null }).
\begin{enumerate}[label=\textup{(\alph*)}]
  \item If $t>0$, pick $R>\rho_K(v)$, and let $D=\R^d\times\Cone_{<R}(L)\times(0,\infty)$, an open neighbourhood of $(0,v,t)$.
  Then $(u,w,s)\mapsto(\psi(\theta(u),(\varepsilon/R)w),s)$ is a PL isomorphism from $D$ onto $W_B\times(0,\infty)$.
  It maps $(\R^d\times\lambda^{-1}(T))\cap D$ onto the stratum $\psi(V'\times T_{<\varepsilon})\times(0,\infty)$ of $B|_{W_B}\times(0,\infty)\in\PLStrat$ for every $T\in\mathcal T$ (Step~1, \lk{lemma.11.2.37}{Lemma\nobreakspace 11.2.37\null }).
  \item If $t=0$ and $v\neq0$, then $L\neq\varnothing$; since $L\to\bar L$ is a coarsening (Step~2) with $\dim L<n$, the induction hypothesis gives $\Cyl_{[0,\infty)}(L\to\bar L)\in\PLStrat$, and \lk{lemma.11.2.37}{Lemma\nobreakspace 11.2.37\null } gives $\R^{d+1}\times\Cyl_{[0,\infty)}(L\to\bar L)\in\PLStrat$.
  Under $\operatorname{split}\colon\Cone(L)\setminus\{0\}\xrightarrow{\cong}\R\times L$ (\lk{lemma.11.2.23}{Lemma\nobreakspace 11.2.23\null }), the open set $\Omega=\R^d\times(\Cone(L)\setminus\{0\})\times[0,\infty)$ is PL isomorphic to $\R^{d+1}\times L\times[0,\infty)$, and the label loci in $\Omega$ become the connected sets $\R^{d+1}\times L_q\times\{0\}$ ($q\in Q_L$) and the nonempty sets $\R^{d+1}\times(T\cap L)\times(0,\infty)$ ($T\in\mathcal T$).
  The connected components of the latter are the products $\R^{d+1}\times C\times(0,\infty)$ over the connected components $C$ of $T\cap L$.
  Hence the component partition of $(\Omega,\lambda)$ is that of $\R^{d+1}\times\Cyl_{[0,\infty)}(L\to\bar L)$.
\end{enumerate}
For each $T\in\mathcal T$, the set $P_T=\{(v,1-\rho_K(v)):v\in T\cap\Cone_{<1}(L)\}$ is homeomorphic to $\varepsilon^{-1}T_{<\varepsilon}$, hence connected.
By \lk{lemma.11.3.13}{Lemma\nobreakspace 11.3.13\null }, $\mathcal L'=\rho'^{-1}(1)$, with strata $L_q\times\{0\}$ ($q\in Q_L$) and $P_T$ ($T\in\mathcal T$), is a compact object of $\PLStrat$, and $c_{\rho'}\colon\Cone(\mathcal L')\xrightarrow{\cong}N$ maps the cone partition onto the component partition of $(N,\lambda)$.

\emph{Step~4: a basic chart at $(x,0)$.}
Fix $\eta\in(0,c)$, and let $W=U\times[0,\eta)$, an open neighbourhood of $(x,0)$ in $X\times J$.
Identify $\Cone(\mathcal L')$ with $N=\Cone(L)\times[0,\infty)$ along $c_{\rho'}$ (Step~3).
Then
\[
  \Psi=\psi^{-1}\times\id_{[0,\eta)}\colon W\xrightarrow{\;\cong\;}V\times\Cone_{<\varepsilon}(L)\times[0,\eta)\subseteq M\times\Cone(\mathcal L')
\]
is a PL homeomorphism onto an open neighbourhood of the origin (\lk{lemma.11.1.23}{Lemma\nobreakspace 11.1.23\null }), and it sends $(x,0)$ to the origin.

For every stratum $S$ of $A$ or $B$ and every interval $I$, the connected components of $(S\cap U)\times I$ are the products $S'\times I$ over the connected components $S'$ of $S\cap U$.
For $A$, these components $S'$ are $\psi(V\times\{0\})=A_\alpha\cap U$ and the sets $\psi(V\times(0,\varepsilon)L_q)$ ($q\in Q_L$) by \lk{section*.1294}{Lemma\nobreakspace 11.2.30\null \nobreakspace\textup{{\textup  {(iii)}}\null }}.
For $B$, they are the sets $\psi(V\times T_{<\varepsilon})$ ($T\in\mathcal T$) by Step~1.
Hence $\Psi$ maps the local components of $\Cyl_J(A\to B)$ in $W$ bijectively onto the sets
\[
  V\times\{(0,0)\},
  \qquad
  V\times(0,\varepsilon)L_q\times\{0\}\quad(q\in Q_L),
  \qquad
  V\times T_{<\varepsilon}\times(0,\eta)\quad(T\in\mathcal T).
\]
By Step~3, these connected sets are the intersections of $\Psi(W)$ with the pieces of $M\times\Cone(\mathcal L')$, so they are the local components of $M\times\Cone(\mathcal L')$ in $\Psi(W)$.
The first of them is the image of the local component of $(x,0)$.

Thus $\Psi$ is a basic chart at $(x,0)$ with link $\mathcal L'$ (\lk{definition.11.2.25}{Definition\nobreakspace 11.2.25\null }).
Its link satisfies $\dim\mathcal L'=\dim L+1\leq\dim_x X=\dim_{(x,0)}(X\times J)-1$, where the last equality holds in a prism triangulation (\lk{definition.11.1.27}{Definition\nobreakspace 11.1.27\null }, \lk{lemma.11.1.21}{Lemma\nobreakspace 11.1.21\null }, \lk{definition.11.1.11}{Definition\nobreakspace 11.1.11\null }).
This completes the induction.

Finally, $J$ with $\{0\}<J\setminus\{0\}$ belongs to $\PLStrat$: it is stratified PL isomorphic to $\DSt{1}$ if $J=[0,c]$ (\lk{lemma.11.4.7}{Lemma\nobreakspace 11.4.7\null }), and it is an open restriction of the face-stratified ray if $J=[0,c)$ (\lk{lemma.11.4.8}{Lemma\nobreakspace 11.4.8\null }, \lk{lemma.11.2.36}{Lemma\nobreakspace 11.2.36\null }).
Hence the PL projection $\Cyl_J(A\to B)\to J$ (\lk{lemma.11.1.23}{Lemma\nobreakspace 11.1.23\null }) is a morphism in $\PLStrat$ (\lk{definition.11.2.26}{Definition\nobreakspace 11.2.26\null }).
\end{proof}

\section{Local triviality implies conicality}\label{sec:conpl-local-triviality}
A finite-dimensional triangulated partition (\lk{definition.11.2.5}{Definition\nobreakspace 11.2.5\null }) belongs to $\PLStrat$ if every point $x$ of a piece $A_x$ admits a piecewise product chart whose manifold factor $V$ satisfies $\dim V\geq\dim A_x$ (\lk{proposition.11.5.11}{Proposition\nobreakspace 11.5.11\null }).
The proof is a downward induction on the dimension of pieces, using \lk{lemma.11.5.5}{Lemma\nobreakspace 11.5.5\null } and \lk{lemma.11.3.9}{Lemma\nobreakspace 11.3.9\null }.
Compare the intrinsic PL CS filtration of a PL CS set in \cite[{Proposition~2.10.14, p.~67}]{Fri20} and its application to $n$-dimensional PL spaces that contain a dense PL $n$-manifold in \cite[{Proposition~2.10.18, p.~68}]{Fri20}.

\begin{lemma}[Piece dimension does not depend on the triangulation]
\label{lem:conpl-piece-dimension-well-defined}
Let $(X,\mathcal X)$ be a triangulated partition (\lk{definition.11.2.5}{Definition\nobreakspace 11.2.5\null }).
Every refinement of a triangulation of $X$ compatible with $\mathcal X$ is compatible with $\mathcal X$.
Consequently, for every piece $A\in\mathcal X$, the quantity
\[
  \sup\bigl\{\dim\sigma:\sigma\in K,\ t(\relint\Delta^\sigma)\subseteq A\bigr\}\in\Z_{\geq0}\cup\{\infty\}
\]
does not depend on the choice of triangulation $(K,t)$ of $X$ compatible with $\mathcal X$.
\end{lemma}
\begin{proof}[prf:conpl-piece-dimension-well-defined]
Let $(K,t)$ be a triangulation of $X$ compatible with $\mathcal X$, and let $(K',t')$ refine $(K,t)$.
For every $\sigma'\in K'$, the simplex $\Delta^{\sigma'}$ maps affinely into $\Delta^\sigma$ for some $\sigma\in K$. In barycentric coordinates of $\Delta^\sigma$, \lk{lemma.11.2.13}{Lemma\nobreakspace 11.2.13\null } places $t'(\relint\Delta^{\sigma'})$ in the relative interior of a single face of $t(\Delta^\sigma)$ and hence in a single piece of $\mathcal X$.
Thus $(K',t')$ is compatible with $\mathcal X$.
Moreover, for every $\sigma\in K$, the open simplex $t(\relint\Delta^\sigma)$ is a union of open simplices $t'(\relint\Delta^{\sigma'})$ ($\sigma'\in K'$) of dimension at most $\dim\sigma$, at least one of which has dimension $\dim\sigma$.
Hence for every piece $A\in\mathcal X$, the displayed supremum takes the same value for $(K,t)$ and $(K',t')$.
Since every two triangulations of $X$ admit a common refinement (\lk{section*.1240}{Lemma\nobreakspace 11.1.13\null \nobreakspace\textup{{\textup  {(i)}}\null }}), the supremum does not depend on the choice of triangulation compatible with $\mathcal X$.
\end{proof}

\begin{definition}[Dimension of a piece]
\label{def:conpl-piece-dimension}
Let $(X,\mathcal X)$ be a triangulated partition (\lk{definition.11.2.5}{Definition\nobreakspace 11.2.5\null }), and let $A\in\mathcal X$.
The \emph{dimension} $\dim A\in\Z_{\geq0}\cup\{\infty\}$ of $A$ is the supremum of \lk{lemma.11.5.1}{Lemma\nobreakspace 11.5.1\null }, which is independent of the compatible triangulation.
\end{definition}

\begin{lemma}[Conically-PL spaces are triangulated partitions]
\label{lem:conpl-plstrat-triangulated}
Every object of $\PLStrat$ (\lk{definition.11.2.26}{Definition\nobreakspace 11.2.26\null }) is a triangulated partition (\lk{definition.11.2.5}{Definition\nobreakspace 11.2.5\null }).
\end{lemma}
\begin{proof}[prf:conpl-plstrat-triangulated]
By \lk{definition.11.2.26}{Definition\nobreakspace 11.2.26\null }, every object of $\PLStrat$ is a partitioned polyhedron with connected strata admitting a compatible triangulation, hence is a triangulated partition (\lk{definition.11.2.5}{Definition\nobreakspace 11.2.5\null }).
\end{proof}

\begin{lemma}[Piecewise isomorphisms preserve $\PLStrat$]
\label{lem:conpl-piecewise-iso-transport}
For every piecewise isomorphism $h\colon(X,\mathcal X)\xrightarrow{\cong}(Y,\mathcal Y)$ of triangulated partitions (\lk{definition.11.2.1}{Definition\nobreakspace 11.2.1\null }, \lk{definition.11.2.5}{Definition\nobreakspace 11.2.5\null }), if $(X,\mathcal X)\in\PLStrat$, then $(Y,\mathcal Y)\in\PLStrat$.
\end{lemma}
\begin{proof}[prf:conpl-piecewise-iso-transport]
Let $(K,t)$ be a triangulation of $X$ compatible with $\mathcal X$.
Since $h\colon X\xrightarrow{\cong}Y$ is a PL homeomorphism, there exists a refinement $(K_1,t_1)$ of $(K,t)$ on which $h\circ t_1$ is affine on every simplex into a simplex of a triangulation of $Y$ (\lk{lemma.11.1.14}{Lemma\nobreakspace 11.1.14\null }).
By \lk{lemma.11.5.1}{Lemma\nobreakspace 11.5.1\null }, $(K_1,t_1)$ is compatible with $\mathcal X$, so $(K_1,h\circ t_1)$ is a triangulation of $Y$ compatible with $\mathcal Y$.
Because $h$ is a PL homeomorphism with $\{h(A):A\in\mathcal X\}=\mathcal Y$, it preserves connected components and local dimensions (\lk{definition.11.1.11}{Definition\nobreakspace 11.1.11\null }).
Composing basic charts of $(X,\mathcal X)$ with $h^{-1}$ therefore yields basic charts of $(Y,\mathcal Y)$ with the same compact links (\lk{definition.11.2.25}{Definition\nobreakspace 11.2.25\null }).
Hence $(Y,\mathcal Y)\in\PLStrat$ (\lk{definition.11.2.26}{Definition\nobreakspace 11.2.26\null }).
\end{proof}

\begin{lemma}[The cone at a one-point piece]
\label{lem:conpl-vertex-cone}
Let $(F,\mathcal F)$ be a triangulated partition (\lk{definition.11.2.5}{Definition\nobreakspace 11.2.5\null }), and let $f_0\in F$ satisfy $\{f_0\}\in\mathcal F$.
Then there exist a compact polyhedron $L$ equipped with a triangulated partition $\mathcal L$, an open neighbourhood $N\subseteq F$ of $f_0$, and a PL homeomorphism $\psi\colon\Cone_{<1}(L)\xrightarrow{\cong}N$ with $\psi(0)=f_0$ such that:
\begin{enumerate}[label=\textup{(\roman*)}]
  \item\ilb{item:conpl-vertex-cone-pieces} the pieces of $\mathcal F|_N$ other than $\{f_0\}$ are the sets $\psi((0,1)L_c)$ for $L_c\in\mathcal L$ (\lk{definition.11.2.15}{Definition\nobreakspace 11.2.15\null });
  \item\ilb{item:conpl-vertex-cone-chart} $\psi^{-1}$ is a basic chart of $(F,\mathcal F)$ at $f_0$ with manifold factor $M=\R^0$ and link $(L,\mathcal L)$ (\lk{definition.11.2.25}{Definition\nobreakspace 11.2.25\null });
  \item\ilb{item:conpl-vertex-cone-link-dim} $\dim L=\dim_{f_0}F-1$;
  \item\ilb{item:conpl-vertex-cone-pos-dim} every piece $F_q\in\mathcal F$ meeting $N\setminus\{f_0\}$ satisfies $\dim F_q\geq1$ (\lk{definition.11.5.2}{Definition\nobreakspace 11.5.2\null }).
\end{enumerate}
\end{lemma}
\begin{proof}[prf:conpl-vertex-cone]
Let $(K,t)$ be a triangulation of $F$ compatible with $\mathcal F$.
The unique open simplex $t(\relint\Delta^\sigma)$ containing $f_0$ lies in $\{f_0\}$, so $\sigma=\{v\}$ for a vertex $v$ of $K$ with $t(v)=f_0$.
Because $K$ is locally finite, $\Link_v K$ is finite (\lk{definition.11.1.27}{Definition\nobreakspace 11.1.27\null }); set $L=\abs{\Link_v K}$.
The affine homeomorphism $\Cone_{\leq1}(\Link_v K)\xrightarrow{\cong}\abs{\{v\}*\Link_v K}$ of \lk{section*.1254}{Lemma\nobreakspace 11.1.30\null \nobreakspace\textup{{\textup  {(i)}}\null }} sends $0$ to $v$ and, for every $y\in L$ and every $s\in(0,1]$, sends $sy$ to $(1-s)v+sy$.
Composed with $t$, this restricts to a PL homeomorphism $\psi\colon\Cone_{<1}(L)\xrightarrow{\cong}N$ onto the open star $N$ of $f_0$ in $(K,t)$, an open neighbourhood of $f_0$ with $\psi(0)=f_0$.
When $L=\varnothing$, we have $N=\{f_0\}$, $\mathcal L=\varnothing$, and $\dim L=-1=\dim_{f_0}F-1$, and all four assertions hold.
Assume now that $L\neq\varnothing$.

\emph{Construction of $\mathcal L$ and assertion~\lk{section*.1337}{\textup{{\textup  {(iv)}}\null }}.}
For every nonempty $\tau\in\Link_v K$ and every $y\in\relint\Delta^\tau$, the open radial segment $\psi((0,1)y)$ lies in $t(\relint\Delta^{\{v\}\cup\tau})$, hence in a single piece $\lambda(y)\in\mathcal F$ with $\dim\lambda(y)\geq\dim(\{v\}\cup\tau)=\dim\tau+1\geq1$.
This defines a label map $\lambda\colon L\to\mathcal F$ with which $\Link_v K$ is compatible (\lk{definition.11.2.6}{Definition\nobreakspace 11.2.6\null }).
Let $\mathcal L$ be the component partition of $(L,\lambda)$, consisting of the connected components of the nonempty fibres of $\lambda$.
Because every $\relint\Delta^\tau$ is connected, $\Link_v K$ is compatible with $\mathcal L$, so $(L,\mathcal L)$ is a triangulated partition.
Every point of $N\setminus\{f_0\}$ lies in $\psi((0,1)y)$ for a unique $y\in L$, so every piece $F_q\in\mathcal F$ meeting $N\setminus\{f_0\}$ equals $\lambda(y)$ for some $y\in L$ and therefore satisfies $\dim F_q\geq1$, proving \lk{section*.1337}{\textup{{\textup  {(iv)}}\null }}.

\emph{Assertions~\lk{section*.1334}{\textup{{\textup  {(i)}}\null }}--\lk{section*.1336}{\textup{{\textup  {(iii)}}\null }}.}
For every $A\in\mathcal F$, we have $A\cap(N\setminus\{f_0\})=\psi((0,1)\lambda^{-1}(A))$.
By \lk{lemma.11.2.23}{Lemma\nobreakspace 11.2.23\null }, $\operatorname{split}_{<1}\colon\Cone_{<1}(L)\setminus\{0\}\xrightarrow{\cong}(0,1)\times L$ maps $(0,1)\lambda^{-1}(A)$ onto $(0,1)\times\lambda^{-1}(A)$.
The connected components of $(0,1)\times\lambda^{-1}(A)$ are the sets $(0,1)\times L_c$ for the connected components $L_c$ of $\lambda^{-1}(A)$.
Since $\{f_0\}\in\mathcal F$, we have $f_0\notin A$ whenever $A\neq\{f_0\}$, so the connected components of the nonempty sets $A\cap N$ ($A\neq\{f_0\}$) are the sets $\psi((0,1)L_c)$ ($L_c\in\mathcal L$), proving \lk{section*.1334}{\textup{{\textup  {(i)}}\null }}.
Consequently, $\psi^{-1}(\{f_0\})=\{0\}=\R^0\times\{0\}$ and $\psi^{-1}$ maps the remaining local components of $(F,\mathcal F)$ in $N$ bijectively onto the local components $(0,1)L_c$ of $\Cone(L)$ in $\Cone_{<1}(L)$, proving \lk{section*.1335}{\textup{{\textup  {(ii)}}\null }}.
Finally, $\dim_{f_0}F=\dim(\{v\}*\Link_v K)=\dim L+1$ (\lk{definition.11.1.11}{Definition\nobreakspace 11.1.11\null }, \lk{definition.11.1.27}{Definition\nobreakspace 11.1.27\null }), proving \lk{section*.1336}{\textup{{\textup  {(iii)}}\null }}.
\end{proof}

\begin{lemma}[Conical points are local]
\label{lem:conpl-conical-point-local}
Let $(X,\mathcal X)$ be a triangulated partition (\lk{definition.11.2.5}{Definition\nobreakspace 11.2.5\null }).
\begin{enumerate}[label=\textup{(\roman*)}]
  \item\ilb{item:conpl-conical-point-local-open} For every open subset $W\subseteq X$ and every $x\in W$, the point $x$ is conical for $\mathcal X$ (\lk{definition.11.2.34}{Definition\nobreakspace 11.2.34\null }) if and only if $x$ is conical for $\mathcal X|_W$.
  \item\ilb{item:conpl-conical-point-local-transport} For every piecewise isomorphism $h\colon(X,\mathcal X)\xrightarrow{\cong}(Y,\mathcal Y)$ and every $x\in X$, the point $x$ is conical for $\mathcal X$ if and only if $h(x)$ is conical for $\mathcal Y$.
  \item\ilb{item:conpl-conical-point-local-openness} The set of points of $X$ that are conical for $\mathcal X$ is open in $X$.
\end{enumerate}
\end{lemma}
\begin{proof}[prf:conpl-conical-point-local]
\emph{Assertion~\lk{section*.1339}{\textup{{\textup  {(i)}}\null }}.}
Let $W\subseteq X$ be open, let $x\in W$, and let $U\subseteq W$ be open.
Triangulate $W$ by simplices contained in simplices of a triangulation of $X$ compatible with $\mathcal X$ (\lk{section*.1244}{Lemma\nobreakspace 11.1.15\null \nobreakspace\textup{{\textup  {(i)}}\null }}).
Each relative simplex interior of $W$ lies in the relative interior of a single simplex of $X$ (\lk{lemma.11.2.13}{Lemma\nobreakspace 11.2.13\null }), hence in one connected component of the intersection of $W$ with a piece of $\mathcal X$.
Thus $(W,\mathcal X|_W)$ is a triangulated partition.
By \lk{lemma.11.2.3}{Lemma\nobreakspace 11.2.3\null }, the local components of $(X,\mathcal X)$ in $U$ coincide with the local components of $(W,\mathcal X|_W)$ in $U$.
Thus every basic chart of $\mathcal X$ at $x$ with domain contained in $W$ is a basic chart of $\mathcal X|_W$ at $x$ with the same link, and conversely (\lk{definition.11.2.25}{Definition\nobreakspace 11.2.25\null }).
By \lk{section*.1292}{Lemma\nobreakspace 11.2.30\null \nobreakspace\textup{{\textup  {(i)}}\null }}, every basic chart of $\mathcal X$ at $x$ with compact link $L\in\PLStrat$ restricts to a shrunk basic chart with the same link whose domain lies in $W$.
Because $W$ is open in $X$, we have $\dim_x W=\dim_x X$, which proves the equivalence.

\emph{Assertion~\lk{section*.1340}{\textup{{\textup  {(ii)}}\null }}.}
Because $h$ and $h^{-1}$ are PL homeomorphisms preserving pieces, connected components, and local dimensions (\lk{definition.11.1.11}{Definition\nobreakspace 11.1.11\null }, \lk{definition.11.2.1}{Definition\nobreakspace 11.2.1\null }), composing basic charts at $x$ with $h^{-1}$ and basic charts at $h(x)$ with $h$ establishes the equivalence (\lk{definition.11.2.25}{Definition\nobreakspace 11.2.25\null }).

\emph{Assertion~\lk{section*.1341}{\textup{{\textup  {(iii)}}\null }}.}
Let $x_0\in X$ be conical for $\mathcal X$, with basic chart $\varphi\colon U\xrightarrow{\cong}V\subseteq M\times\Cone(L)$ where $L\in\PLStrat$ is compact.
By \lk{lemma.11.2.38}{Lemma\nobreakspace 11.2.38\null } and \lk{lemma.11.2.37}{Lemma\nobreakspace 11.2.37\null }, $M\times\Cone(L)\in\PLStrat$, so its open restriction to $V$ belongs to $\PLStrat$ (\lk{lemma.11.2.36}{Lemma\nobreakspace 11.2.36\null }), and every point of $V$ is conical for it (\lk{definition.11.2.26}{Definition\nobreakspace 11.2.26\null }).
By \lk{section*.1288}{Definition\nobreakspace 11.2.25\null \nobreakspace\textup{{\textup  {(iii)}}\null }} and \lk{lemma.11.2.3}{Lemma\nobreakspace 11.2.3\null }, $\varphi$ is a piecewise isomorphism from $(U,\mathcal X|_U)$ onto this restriction.
By \lk{section*.1340}{\textup{{\textup  {(ii)}}\null }} and \lk{section*.1339}{\textup{{\textup  {(i)}}\null }}, every point of the open neighbourhood $U$ of $x_0$ is conical for $\mathcal X$.
\end{proof}

\begin{corollary}[Conically-PL means conical at every point]
\label{cor:conpl-conical-characterization}
For every triangulated partition $(X,\mathcal X)$ (\lk{definition.11.2.5}{Definition\nobreakspace 11.2.5\null }), one has $(X,\mathcal X)\in\PLStrat$ if and only if every point of $X$ is conical for $\mathcal X$ (\lk{definition.11.2.34}{Definition\nobreakspace 11.2.34\null }).
\end{corollary}
\begin{proof}[prf:conpl-conical-characterization]
If $(X,\mathcal X)\in\PLStrat$, then every point of $X$ is conical by \lk{definition.11.2.26}{Definition\nobreakspace 11.2.26\null }.
Conversely, if every point of $X$ is conical for $\mathcal X$, then \lk{lemma.11.2.35}{Lemma\nobreakspace 11.2.35\null } with $W=X$ yields $(X,\mathcal X|_X)\in\PLStrat$; because every piece of $\mathcal X$ is connected, $\mathcal X|_X=\mathcal X$.
\end{proof}

\begin{definition}[Piecewise product charts]
\label{def:conpl-piecewise-product-chart}
Let $(X,\mathcal X)$ be a triangulated partition (\lk{definition.11.2.5}{Definition\nobreakspace 11.2.5\null }) and let $x\in X$.
A \emph{piecewise product chart} of $(X,\mathcal X)$ at $x$ is a tuple $(O,V,(F,\mathcal F),\varphi)$ consisting of:
\begin{enumerate}[label=\textup{(\arabic*)}]
  \item an open neighbourhood $O\subseteq X$ of $x$;
  \item a connected PL manifold with boundary $V$;
  \item a triangulated partition $(F,\mathcal F)$;
  \item a piecewise isomorphism $\varphi\colon(V\times F,\{V\times F_q\}_{F_q\in\mathcal F})\xrightarrow{\cong}(O,\mathcal X|_O)$.
\end{enumerate}
\end{definition}

\begin{lemma}[Pieces of a piecewise product have dimension at least $\dim V+\dim\tau$]
\label{lem:conpl-product-piece-dimension}
Let $(X,\mathcal X)$ be a triangulated partition with $\dim X<\infty$, let $(O,V,(F,\mathcal F),\varphi)$ be a piecewise product chart of $(X,\mathcal X)$ at $x\in X$ (\lk{definition.11.5.8}{Definition\nobreakspace 11.5.8\null }), and let $(J,u)$ be a triangulation of $F$ compatible with $\mathcal F$.
For every piece $F_q\in\mathcal F$ and every simplex $\tau\in J$ with $u(\relint\Delta^\tau)\subseteq F_q$, the piece $A'\in\mathcal X$ containing $\varphi(V\times F_q)$ satisfies
\[
  \dim V+\dim\tau\leq\dim A'.
\]
\end{lemma}
\begin{proof}[prf:conpl-product-piece-dimension]
Let $(K,t)$ be a triangulation of $X$ compatible with $\mathcal X$.
Choose a compact $(\dim V)$-simplex $\Delta_V\subseteq V$ and a compact $(\dim\tau)$-simplex $\Delta'\subseteq u(\relint\Delta^\tau)$.
Then $\varphi(\Delta_V\times\Delta')$ is a compact subpolyhedron of $X$ of dimension $\dim V+\dim\tau$ (\lk{definition.11.1.11}{Definition\nobreakspace 11.1.11\null }, \lk{definition.11.1.22}{Definition\nobreakspace 11.1.22\null }, \lk{section*.1248}{Lemma\nobreakspace 11.1.17\null \nobreakspace\textup{{\textup  {(ii)}}\null }}) contained in $A'$, hence contained in the closed subpolyhedron $\bigcup_{\sigma\in K,\,\dim\sigma\leq\dim A'}t(\Delta^\sigma)$ of dimension at most $\dim A'$.
Refining a triangulation of that closed subpolyhedron to contain $\varphi(\Delta_V\times\Delta')$ (\lk{proposition.A.11.8}{Proposition\nobreakspace A.11.8\null }, \lk{section*.1240}{Lemma\nobreakspace 11.1.13\null \nobreakspace\textup{{\textup  {(i)}}\null }}) gives $\dim V+\dim\tau\leq\dim A'$.
\end{proof}

\begin{lemma}[The cone along a piece]
\label{lem:conpl-cone-along-a-piece}
Let $(X,\mathcal X)$ be a triangulated partition with $\dim X<\infty$, let $A\in\mathcal X$, let $x\in A$, and let $(O,V,(F,\mathcal F),\varphi)$ be a piecewise product chart of $(X,\mathcal X)$ at $x$ (\lk{definition.11.5.8}{Definition\nobreakspace 11.5.8\null }) with $\dim V\geq\dim A$ and $\varphi^{-1}(x)=(v_0,f_0)$.
Assume that every point of $O$ lying in a piece of $\mathcal X$ of dimension strictly greater than $\dim A$ is conical for $\mathcal X$ (\lk{definition.11.2.34}{Definition\nobreakspace 11.2.34\null }).
Then:
\begin{enumerate}[label=\textup{(\roman*)}]
  \item\ilb{item:conpl-cone-along-a-piece-dim} $\dim V=\dim A$;
  \item\ilb{item:conpl-cone-along-a-piece-point} $\{f_0\}\in\mathcal F$;
  \item\ilb{item:conpl-cone-along-a-piece-conical} $x$ is conical for $\mathcal X$, admitting a basic chart with manifold factor of dimension $\dim V$ whose link $(L,\mathcal L)\in\PLStrat$ is the link of $(F,\mathcal F)$ at $f_0$ produced by \lk{lemma.11.5.5}{Lemma\nobreakspace 11.5.5\null }.
\end{enumerate}
\end{lemma}
\begin{proof}[prf:conpl-cone-along-a-piece]
Let $(J,u)$ be a triangulation of $F$ compatible with $\mathcal F$.

\emph{Step~1: $\dim V=\dim A$ and $\{f_0\}\in\mathcal F$.}
Let $F_0\in\mathcal F$ be the piece containing $f_0$.
Since $\varphi(V\times F_0)$ is the piece of $\mathcal X|_O$ containing $x$, it lies in $A$.
Applying \lk{lemma.11.5.9}{Lemma\nobreakspace 11.5.9\null } to $F_0$ with $A'=A$ and using $\dim V\geq\dim A$ shows that every simplex $\tau\in J$ with $u(\relint\Delta^\tau)\subseteq F_0$ satisfies $\dim V+\dim\tau\leq\dim A\leq\dim V$.
This forces $\dim V=\dim A$ and $\dim\tau=0$ for every such $\tau$, proving \lk{section*.1345}{\textup{{\textup  {(i)}}\null }}.
Hence $F_0$ consists solely of vertices of the locally finite triangulation $(J,u)$, so $F_0$ is discrete; since $F_0$ is connected, $F_0=\{f_0\}$, proving \lk{section*.1346}{\textup{{\textup  {(ii)}}\null }}.

\emph{Step~2: construction of the candidate basic chart $\Phi$ at $x$.}
Apply \lk{lemma.11.5.5}{Lemma\nobreakspace 11.5.5\null } to $(F,\mathcal F)$ at $f_0$ to obtain a compact polyhedron $L$ with triangulated partition $\mathcal L$, an open neighbourhood $N\subseteq F$ of $f_0$, and a PL homeomorphism $\psi\colon\Cone_{<1}(L)\xrightarrow{\cong}N$ with $\psi(0)=f_0$ and $\dim L=\dim_{f_0}F-1$.
Put $m=\dim V$, and let $M=\R^m$ if $v_0$ is an interior point of $V$, or $M=\R^{m-1}\times[0,\infty)$ if $v_0\in\partial V$.
Choose a connected open neighbourhood $V_0\subseteq V$ of $v_0$ and a PL homeomorphism $\chi\colon V_0\xrightarrow{\cong}V_1$ onto an open neighbourhood $V_1$ of $0$ in $M$ with $\chi(v_0)=0$.
Set $U_x=\varphi(V_0\times N)$, an open neighbourhood of $x$ contained in $O$, and define
\[
  \Phi=(\chi\times\psi^{-1})\circ\varphi^{-1}|_{U_x}\colon U_x\xrightarrow{\;\cong\;}V_1\times\Cone_{<1}(L).
\]
Then $V_1\times\Cone_{<1}(L)$ is an open neighbourhood of $(0,0)$ in $M\times\Cone(L)$ with $\Phi(x)=(0,0)$.
By \lk{definition.11.5.8}{Definition\nobreakspace 11.5.8\null }, the pieces of $\mathcal X|_O$ are the sets $\varphi(V\times F_q)$ ($F_q\in\mathcal F$).
By \lk{lemma.11.2.3}{Lemma\nobreakspace 11.2.3\null }, the local components of $(X,\mathcal X)$ in $U_x$ coincide with the connected components of the sets $\varphi(V\times F_q)\cap U_x=\varphi(V_0\times(F_q\cap N))$ ($F_q\in\mathcal F$).
Because $V_0$ is connected, \lk{section*.1334}{Lemma\nobreakspace 11.5.5\null \nobreakspace\textup{{\textup  {(i)}}\null }} identifies these components through $\Phi$ with $V_1\times\{0\}$ and the sets $V_1\times(0,1)L_c$ ($L_c\in\mathcal L$), which are the local components of $M\times\Cone(L)$ in $V_1\times\Cone_{<1}(L)$ (\lk{definition.11.2.15}{Definition\nobreakspace 11.2.15\null }).
In particular, $\Phi$ maps the local component $\varphi(V_0\times\{f_0\})$ of $x$ in $U_x$ onto $V_1\times\{0\}$.
Thus $\Phi$ is a basic chart of $(X,\mathcal X)$ at $x$ with manifold factor $M$ and link $(L,\mathcal L)$ (\lk{definition.11.2.25}{Definition\nobreakspace 11.2.25\null }).
Moreover, since $\varphi$ is a PL homeomorphism onto the open subset $O\subseteq X$, local dimensions in product polyhedra (\lk{definition.11.1.11}{Definition\nobreakspace 11.1.11\null }, \lk{definition.11.1.22}{Definition\nobreakspace 11.1.22\null }) give $\dim_x X=\dim_{v_0}V+\dim_{f_0}F=m+\dim L+1$, so $\dim L\leq\dim_x X-1$.

\emph{Step~3: $(L,\mathcal L)\in\PLStrat$, so $x$ is conical.}
If $L=\varnothing$, then $(L,\mathcal L)\in\PLStrat$ vacuously (\lk{definition.11.2.26}{Definition\nobreakspace 11.2.26\null }), so $\Phi$ witnesses that $x$ is conical.
Assume now that $L\neq\varnothing$.
Choose a PL open cube $B\subseteq V_1\cap\operatorname{int}(M)$ (with $B=\{0\}$ when $m=0$), so that $B\simeq_{\PL}\R^m$, and set
\[
  W=\Phi^{-1}\bigl(B\times(\Cone_{<1}(L)\setminus\{0\})\bigr),
\]
an open subset of $X$ contained in $U_x\subseteq O$.
Every point of $W$ lies in $\varphi(V\times F_q)$ for some piece $F_q\in\mathcal F$ meeting $N\setminus\{f_0\}$.
By \lk{section*.1337}{Lemma\nobreakspace 11.5.5\null \nobreakspace\textup{{\textup  {(iv)}}\null }}, $\dim F_q\geq1$, so there exists $\tau\in J$ with $\dim\tau\geq1$ and $u(\relint\Delta^\tau)\subseteq F_q$.
By \lk{lemma.11.5.9}{Lemma\nobreakspace 11.5.9\null }, the piece $A'\in\mathcal X$ containing $\varphi(V\times F_q)$ satisfies $\dim A'\geq\dim V+1=\dim A+1>\dim A$.
By hypothesis, every point of $W$ is conical for $\mathcal X$, so \lk{lemma.11.2.35}{Lemma\nobreakspace 11.2.35\null } yields $(W,\mathcal X|_W)\in\PLStrat$.
As in Step~2, $\Phi|_W$ is a piecewise isomorphism from $(W,\mathcal X|_W)$ onto $B\times(\Cone_{<1}(L)\setminus\{0\})$, partitioned into the sets $B\times(0,1)L_c$ ($L_c\in\mathcal L$).
Applying \lk{lemma.11.2.23}{Lemma\nobreakspace 11.2.23\null } to the piece-label map $L\to\mathcal L$ (\lk{definition.11.2.6}{Definition\nobreakspace 11.2.6\null }) and crossing with $B\simeq_{\PL}\R^m$ yields a piecewise isomorphism from $(W,\mathcal X|_W)$ onto $(\R^{m+1}\times L,\R^{m+1}\times\mathcal L)$.
By \lk{lemma.11.5.4}{Lemma\nobreakspace 11.5.4\null }, $(\R^{m+1}\times L,\R^{m+1}\times\mathcal L)\in\PLStrat$, and by \lk{lemma.11.3.9}{Lemma\nobreakspace 11.3.9\null }, $(L,\mathcal L)\in\PLStrat$.
Because $L$ is compact with $\dim L\leq\dim_x X-1$, $\Phi$ shows that $x$ is conical for $\mathcal X$ (\lk{definition.11.2.34}{Definition\nobreakspace 11.2.34\null }), proving \lk{section*.1347}{\textup{{\textup  {(iii)}}\null }}.
\end{proof}

\begin{proposition}[Local triviality along pieces implies conicality]
\label{prop:conpl-local-triviality-conical}
Let $(X,\mathcal X)$ be a triangulated partition with $\dim X<\infty$ (\lk{definition.11.2.5}{Definition\nobreakspace 11.2.5\null }).
Assume that for every $x\in X$, lying in the piece $A_x\in\mathcal X$, there exists a piecewise product chart $(O,V,(F,\mathcal F),\varphi)$ of $(X,\mathcal X)$ at $x$ (\lk{definition.11.5.8}{Definition\nobreakspace 11.5.8\null }) with $\dim V\geq\dim A_x$.
Then $(X,\mathcal X)\in\PLStrat$.
Moreover, for every $x\in X$ and every piecewise product chart $(O,V,(F,\mathcal F),\varphi)$ of $(X,\mathcal X)$ at $x$ with $\dim V\geq\dim A_x$ and $\varphi^{-1}(x)=(v_0,f_0)$, one has $\dim V=\dim A_x$ and $\{f_0\}\in\mathcal F$, and $x$ admits a basic chart with manifold factor of dimension $\dim V$ whose link $(L,\mathcal L)\in\PLStrat$ is the link of $(F,\mathcal F)$ at $f_0$ produced by \lk{lemma.11.5.5}{Lemma\nobreakspace 11.5.5\null }.
\end{proposition}
\begin{proof}[prf:conpl-local-triviality-conical]
For every integer $-1\leq k\leq\dim X$, let $(I_k)$ be the statement that every point $x\in X$ lying in a piece $A_x\in\mathcal X$ with $\dim A_x>k$ is conical for $\mathcal X$ (\lk{definition.11.2.34}{Definition\nobreakspace 11.2.34\null }).
The base case $(I_{\dim X})$ holds vacuously because every piece has dimension at most $\dim X$.
Let $0\leq k\leq\dim X$ and assume $(I_k)$.
For every point $x\in X$ lying in a piece $A_x\in\mathcal X$ with $\dim A_x=k$, choose a piecewise product chart $(O,V,(F,\mathcal F),\varphi)$ at $x$ as in the hypothesis.
By $(I_k)$, every point of $O$ lying in a piece of $\mathcal X$ of dimension strictly greater than $k=\dim A_x$ is conical for $\mathcal X$, so \lk{lemma.11.5.10}{Lemma\nobreakspace 11.5.10\null } shows that $x$ is conical for $\mathcal X$.
Points in pieces of dimension strictly greater than $k$ are already conical by $(I_k)$, so $(I_{k-1})$ holds.
By downward induction, $(I_{-1})$ holds, so every point of $X$ is conical for $\mathcal X$.
Hence $(X,\mathcal X)\in\PLStrat$ by \lk{corollary.11.5.7}{Corollary\nobreakspace 11.5.7\null }.
Finally, for every $x\in X$ and every piecewise product chart $(O,V,(F,\mathcal F),\varphi)$ at $x$ with $\dim V\geq\dim A_x$, applying \lk{lemma.11.5.10}{Lemma\nobreakspace 11.5.10\null } using $(I_{\dim A_x})$ yields the remaining assertions.
\end{proof}

\endgroup 
\begingroup 
\nn{}

\chapter{The PL Ehresmann Theorem}\label{chap:ehres-ehresmann}

Let $q\colon E\to B$ be a proper PL map with local products preserving a PL map $\Phi$ and the label loci of $\lambda$, over a compact base $B$ that is PL contractible to $b_*$.
By the PL Ehresmann Theorem, every prescribed product of $q$ at $b_*$ extends to a product $E_{b_*}\times B\cong E$ (\lk{theorem.12.1.12}{Theorem\nobreakspace 12.1.12\null }).
The interval argument uses a PL partition of unity and graph interpolation (\lk{proposition.12.1.10}{Proposition\nobreakspace 12.1.10\null }).
Siebenmann's Union Lemma joins two product charts by a different argument (\cite[{Union Lemma~6.9, p.~150}]{Sie72}).

This chapter relies on \lk{section.A.9}{Section\nobreakspace A.9\null } and \lk{section.A.11}{Section\nobreakspace A.11\null } of the literature appendix.

\section{Globalizing local products}\label{sec:ehres-theorem}

\begin{definition}[Local products preserving a map and label loci]
\label{def:ehres-local-products}
Let $q\colon E\to B$ and $\Phi\colon E\to Z$ be PL maps of polyhedra (\lk{definition.11.1.6}{Definition\nobreakspace 11.1.6\null }), and let $\lambda\colon E\to\mathcal A'$ be a map to a set $\mathcal A'$.
The nonempty fibres $\lambda^{-1}(a)$ ($a\in\mathcal A'$) are the \emph{label loci} of $\lambda$ (compare \lk{definition.11.2.6}{Definition\nobreakspace 11.2.6\null }).
Write $E_b=q^{-1}(b)$ for $b\in B$.
A \emph{chart} of $q$ preserving $\Phi$ and the label loci of $\lambda$ consists of:
\begin{enumerate}[label=\textup{(\arabic*)}]
  \item a polyhedron $V$ with a map $\lambda_V\colon V\to\mathcal A'$;
  \item a relatively open subset $J\subseteq B$;
  \item a PL map $u\colon V\to Z$;
  \item a PL homeomorphism $\phi\colon V\times J\xrightarrow{\;\cong\;}O$ onto an open subset $O\subseteq E$;
\end{enumerate}
such that, for every $(v,b)\in V\times J$,
\[
  q\bigl(\phi(v,b)\bigr)=b,
  \qquad
  \Phi\bigl(\phi(v,b)\bigr)=u(v),
  \qquad
  \lambda\bigl(\phi(v,b)\bigr)=\lambda_V(v).
\]
We say that $q$ has \emph{local products preserving $\Phi$ and the label loci of $\lambda$} if the images of its charts cover $E$.
For a family of subsets $(D_\alpha)_{\alpha\in\mathcal A}$ of $E$, we say that a chart or product \emph{preserves $(D_\alpha)_{\alpha\in\mathcal A}$} if it preserves the label loci of the map $E\to\mathcal P(\mathcal A)$, $e\mapsto\{\alpha\in\mathcal A:e\in D_\alpha\}$.
\end{definition}

\begin{definition}[Normalized products]
\label{def:ehres-normalized-product}
Let $q$, $\Phi$, and $\lambda$ be as in \lk{definition.12.1.1}{Definition\nobreakspace 12.1.1\null }, and fix $b_*\in B$.
A \emph{normalized product} of $q$ at $b_*$ preserving $\Phi$ and the label loci of $\lambda$ is a PL homeomorphism
\[
  G\colon E_{b_*}\times B\xrightarrow{\;\cong\;}E
\]
such that, for every $(x,b)\in E_{b_*}\times B$,
\[
  q\bigl(G(x,b)\bigr)=b,
  \qquad
  \Phi\bigl(G(x,b)\bigr)=\Phi(x),
  \qquad
  G(x,b_*)=x,
  \qquad
  \lambda\bigl(G(x,b)\bigr)=\lambda(x).
\]
\end{definition}

\begin{definition}[Prescribed product]
\label{def:ehres-prescribed-product}
Let $q$, $\Phi$, and $\lambda$ be as in \lk{definition.12.1.1}{Definition\nobreakspace 12.1.1\null }, and fix $b_*\in B$.
A \emph{prescribed product} of $q$ at $b_*$ consists of an open subset $O\subseteq E$, a normalized product
\[
  \Theta\colon O_*\times B\xrightarrow{\;\cong\;}O,
  \qquad
  O_*=O\cap E_{b_*},
\]
of $q|_O\colon O\to B$ at $b_*$ preserving $\Phi|_O$ and the label loci of $\lambda|_O$ (\lk{definition.12.1.2}{Definition\nobreakspace 12.1.2\null }, \lk{definition.11.1.16}{Definition\nobreakspace 11.1.16\null }), and a compact subpolyhedron $A\subseteq O_*$.
A PL homeomorphism $G\colon E_{b_*}\times B\xrightarrow{\cong}E$ \emph{extends} the prescribed product if, for every $(a,b)\in A\times B$, $G(a,b)=\Theta(a,b)$.
\end{definition}

\begin{lemma}[Comparison of PL functions on a compact polyhedron]
\label{lem:ehres-simplicial-lipschitz}
Let $A$ be a compact polyhedron and $u,v\colon A\to\R_{\geq0}$ PL functions with $v^{-1}(0)\subseteq u^{-1}(0)$.
Then $u\leq Cv$ on $A$ for some $C\geq0$.
In particular, if $A\subseteq\R^N$ and the inclusion $A\to\R^N$ is PL, then for every PL map $f\colon A\to\R^d$ there exists $C\geq0$ such that
\[
  \norm{f(x)-f(y)}_1\leq C\norm{x-y}_1
  \qquad(x,y\in A).
\]
\end{lemma}
\begin{proof}[prf:ehres-simplicial-lipschitz]
Applying \lk{lemma.11.1.14}{Lemma\nobreakspace 11.1.14\null } to $u$ and then to $v$ gives a triangulation of $A$, finite by \lk{lemma.11.1.12}{Lemma\nobreakspace 11.1.12\null }, on every simplex of which $u$ and $v$ are affine.
Take $C$ to be the maximum of $0$ and all ratios $u(w)/v(w)$ at vertices with $v(w)>0$.
At the remaining vertices both functions vanish.
Hence $u\leq Cv$ at all vertices, and hence on every simplex.
For the Lipschitz bound, apply the comparison on $A\times A$ to $u(x,y)=\norm{f(x)-f(y)}_1$ and $v(x,y)=\norm{x-y}_1$.
Both are PL on $A\times A$, since $f$ and the inclusion $A\to\R^N$ are PL (\lk{lemma.11.1.23}{Lemma\nobreakspace 11.1.23\null }, \lk{proposition.A.11.2}{Proposition\nobreakspace A.11.2\null }, \lk{section*.1241}{Lemma\nobreakspace 11.1.13\null \nobreakspace\textup{{\textup  {(ii)}}\null }}), and $v(x,y)=0$ implies $u(x,y)=0$.
\end{proof}

\begin{lemma}[Stationary PL contraction of a convex polytope]
\label{lem:ehres-stationary-contraction}
Let $B\subseteq\R^N$ be a nonempty compact convex polytope and fix $b_*\in B$.
Then there exists a PL map $H\colon B\times[0,1]\to B$ such that, for every $b\in B$, $H(b,0)=b_*$ and $H(b,1)=b$, and for every $s\in[0,1]$, $H(b_*,s)=b_*$.
\end{lemma}
\begin{proof}[prf:ehres-stationary-contraction]
Triangulate the compact convex polytope $B\times[0,1]$ compatibly with its closed subpolyhedra $B\times\{0\}$, $B\times\{1\}$, and $\{b_*\}\times[0,1]$ (\lk{proposition.A.11.1}{Proposition\nobreakspace A.11.1\null }, \lk{proposition.A.11.8}{Proposition\nobreakspace A.11.8\null }).
Define $H$ on vertices by sending $(p,1)\mapsto p$ and every other vertex to $b_*$, and extend affinely over each simplex.
Since $B$ is convex, $H(B\times[0,1])\subseteq B$, and $H$ is PL (\lk{proposition.A.11.2}{Proposition\nobreakspace A.11.2\null }).
Evaluating at the vertices of $B\times\{0\}$, $B\times\{1\}$, and $\{b_*\}\times[0,1]$ gives $H(b,0)=b_*$, $H(b,1)=b$, and $H(b_*,s)=b_*$.
\end{proof}

\begin{lemma}[PL maps into a convex set form a contractible Kan complex]
\label{lem:emod-pl-convex-kan}
Let $d\geq1$, and let $I\subseteq\R^d$ be a nonempty convex subset.
Then the simplicial set $\mathcal P(I)$ whose $p$-simplices are the PL maps $\Delta^p\to\R^d$ with image in $I$ (with simplicial operators given by precomposition with external ordinal maps) is a contractible Kan complex.
\end{lemma}
\begin{proof}[prf:emod-pl-convex-kan]
Fix $x_*\in I$, which fills $\partial\Delta^0\to\mathcal P(I)$.
For $p\geq1$, a simplicial map $\partial\Delta^p\to\mathcal P(I)$ specifies a PL map $f\colon\partial\Delta^p\to\R^d$ with image in $I$ (\lk{proposition.A.11.2}{Proposition\nobreakspace A.11.2\null }).
Choose a finite triangulation of $\partial\Delta^p$ on which $f$ is affine, and cone it to the barycentre of $\Delta^p$ with value $x_*$ (\lk{proposition.A.11.2}{Proposition\nobreakspace A.11.2\null }, \lk{proposition.A.11.8}{Proposition\nobreakspace A.11.8\null }).
Convexity of $I$ ensures that the resulting PL extension $\Delta^p\to\R^d$ takes values in $I$, giving a $p$-simplex of $\mathcal P(I)$.
Hence $\mathcal P(I)\to\Delta^0$ is a trivial Kan fibration (\lk{proposition.A.9.10}{Proposition\nobreakspace A.9.10\null }), so $\mathcal P(I)$ is a contractible Kan complex.
\end{proof}

\begin{construction}[Pullback along a homotopy]
\label{con:ehres-homotopy-pullback}
Let $q$, $\Phi$, and $\lambda$ be as in \lk{definition.12.1.1}{Definition\nobreakspace 12.1.1\null }, let $X$ be a polyhedron, and let $H\colon X\times[0,1]\to B$ be a PL map.
The \emph{pullback} of $q$ along $H$ is the polyhedral fibre product (\lk{definition.11.1.25}{Definition\nobreakspace 11.1.25\null })
\[
  H^*E=\bigl\{(e,x,t)\in E\times X\times[0,1]:q(e)=H(x,t)\bigr\},
\]
equipped with the PL maps
\[
  \pi\colon H^*E\longrightarrow[0,1],\quad(e,x,t)\longmapsto t,
  \qquad
  (\Phi,\pr_X)\colon H^*E\longrightarrow Z\times X,\quad(e,x,t)\longmapsto(\Phi(e),x),
\]
and the pulled-back label map $\widetilde\lambda\colon H^*E\to\mathcal A'$, $(e,x,t)\mapsto\lambda(e)$.
For $t\in[0,1]$, write $H_t^*E=\pi^{-1}(t)$.
\end{construction}

\begin{hypothesis}[Proper maps with local products]
\label{hyp:ehres-proper-local-products}
Let $q\colon E\to B$ and $\Phi\colon E\to Z$ be PL maps of polyhedra, and let $\lambda\colon E\to\mathcal A'$ be a map such that $q$ is proper and has local products preserving $\Phi$ and the label loci of $\lambda$ (\lk{definition.12.1.1}{Definition\nobreakspace 12.1.1\null }).
\end{hypothesis}

\begin{lemma}[Local products of a pullback along a homotopy]
\label{lem:ehres-homotopy-pullback-products}
Assume \lk{hypothesis.12.1.8}{Hypothesis\nobreakspace 12.1.8\null }, let $X$ be a compact polyhedron, let $H\colon X\times[0,1]\to B$ be a PL map, and form the pullback $\pi\colon H^*E\to[0,1]$ with $(\Phi,\pr_X)$ and $\widetilde\lambda$ (\lk{construction.12.1.7}{Construction\nobreakspace 12.1.7\null }).
\begin{enumerate}[label=\textup{(\roman*)}]
  \item\ilb{item:ehres-homotopy-pullback-compact} The polyhedron $H^*E$ is compact, so $\pi$ is proper.
  \item\ilb{item:ehres-homotopy-pullback-chart} For every chart $\phi\colon V\times J\xrightarrow{\cong}O$ of $q$ with $\Phi\circ\phi=u\circ\pr_V$ and $\lambda\circ\phi=\lambda_V\circ\pr_V$, every open subset $U_X\subseteq X$, and every relatively open interval $I_0\subseteq[0,1]$ satisfying $H(U_X\times I_0)\subseteq J$, the map
  \[
    \psi\colon(V\times U_X)\times I_0\xrightarrow{\;\cong\;}H^*E\cap(O\times U_X\times I_0),
    \qquad
    \psi(v,x,s)=\bigl(\phi(v,H(x,s)),\,x,\,s\bigr),
  \]
  is a chart of $\pi$ preserving $(\Phi,\pr_X)$ and the label loci of $\widetilde\lambda$.
  In particular, $\pi$ has local products preserving $(\Phi,\pr_X)$ and the label loci of $\widetilde\lambda$.
\end{enumerate}
\end{lemma}
\begin{proof}[prf:ehres-homotopy-pullback-products]
\emph{Assertion~\lk{section*.1353}{\textup{{\textup  {(i)}}\null }}.}
The image $H(X\times[0,1])$ is compact, so $E_H:=q^{-1}(H(X\times[0,1]))$ is compact by properness of $q$.
The pullback $H^*E$ (\lk{construction.12.1.7}{Construction\nobreakspace 12.1.7\null }) is the inverse image of the closed diagonal of $B$ under $q|_{E_H}\times H$, hence closed in the compact space $E_H\times X\times[0,1]$.
Thus $H^*E$ is compact and $\pi$ is proper.

\emph{Assertion~\lk{section*.1354}{\textup{{\textup  {(ii)}}\null }}.}
By \lk{definition.11.1.16}{Definition\nobreakspace 11.1.16\null }, \lk{definition.11.1.22}{Definition\nobreakspace 11.1.22\null }, \lk{section*.1241}{Lemma\nobreakspace 11.1.13\null \nobreakspace\textup{{\textup  {(ii)}}\null }}, \lk{lemma.11.1.23}{Lemma\nobreakspace 11.1.23\null }, and \lk{lemma.11.1.24}{Lemma\nobreakspace 11.1.24\null }, $U_X$ and $V\times U_X$ are polyhedra, and $\psi$ is a PL homeomorphism with inverse $(e',x,s)\mapsto(\pr_V\phi^{-1}(e'),x,s)$.
For every $(v,x,s)\in(V\times U_X)\times I_0$, we have $\pi(\psi(v,x,s))=s$, $(\Phi,\pr_X)(\psi(v,x,s))=(u(v),x)$, and $\widetilde\lambda(\psi(v,x,s))=\lambda_V(v)$.
Hence $\psi$ is a chart of $\pi$ preserving $(\Phi,\pr_X)$ and the label loci of $\widetilde\lambda$.
For every $(e,x,t)\in H^*E$, choosing a chart $\phi\colon V\times J\xrightarrow{\cong}O$ of $q$ at $e$, an open neighbourhood $U_X\subseteq X$ of $x$, and a relatively open interval $I_0\subseteq[0,1]$ containing $t$ with $H(U_X\times I_0)\subseteq J$ (by continuity of $H$) covers $(e,x,t)$ by the image of $\psi$.
\end{proof}

\needspace{10\baselineskip}
\begin{proposition}[Products over compact intervals]
\label{prop:ehres-interval-products}
Assume \lk{hypothesis.12.1.8}{Hypothesis\nobreakspace 12.1.8\null } with $B=[a,b]$ ($a\leq b$), and fix $t_*\in B$.
Then every prescribed product of $q$ at $t_*$ (\lk{definition.12.1.3}{Definition\nobreakspace 12.1.3\null }) extends to a normalized product $G\colon E_{t_*}\times B\xrightarrow{\cong}E$ (\lk{definition.12.1.2}{Definition\nobreakspace 12.1.2\null }).
In particular, taking the empty prescribed product, a normalized product of $q$ at $t_*$ exists.
\end{proposition}
\begin{proof}[prf:ehres-interval-products]
Write $I=[a,b]$.
If $E=\varnothing$ or $a=b$, the assertion holds with $G=\pr_E$; assume $E\neq\varnothing$ and $a<b$.
Since $q$ is proper, $E$ is compact.
The image $q(E)$ is open in $I$ by local products and closed by compactness, so $q(E)=I$.
Fix a prescribed product $\Theta\colon O_*\times I\xrightarrow{\cong}O$ at $t_*$ around a compact subpolyhedron $A\subseteq O_*$.
Given $c\in[a,b)$ and a prescribed product $\Xi\colon U_*\times I\xrightarrow{\cong}U$ of $q$ at $c$ around a compact subpolyhedron $A_0\subseteq U_*$, Steps~1--4 construct a normalized product over $[c,c+\varepsilon]\subseteq I$ for some $\varepsilon>0$ extending $\Xi$ on $A_0\times[c,c+\varepsilon]$; translating $I$, we assume $c=0$ in Steps~1--4.
Step~5 then applies Steps~1--4 to induced prescribed products $\Theta^{(c)}$ around $A_c=\Theta(A\times\{c\})$ and chains the resulting local products over $I$.

\emph{Step~1: a PL partition of unity subordinate to charts $\phi_i$.}
Take $\phi_1=\Xi$, and choose a compact subpolyhedron $W_1\subseteq U_*$ with $A_0\subseteq\operatorname{int}W_1$.
The set $E_0\setminus\phi_1(\operatorname{int}W_1\times\{0\})$ is compact and disjoint from the closed set $\Xi(A_0\times I)$.
Hence there are charts $\phi_i\colon V_i\times J_i\xrightarrow{\cong}O_i$ ($2\leq i\leq m$) of $q$ and compact subpolyhedra $W_i\subseteq V_i$ such that the sets $\phi_i(\operatorname{int}W_i\times\{0\})$ ($1\leq i\leq m$) cover $E_0$ and $\phi_i(W_i\times\{0\})\cap\Xi(A_0\times I)=\varnothing$ for $i\geq2$.
Since $q$ is proper, every open neighbourhood of $E_0$ contains $q^{-1}([0,r])$ for some $r>0$ with $[0,r]\subseteq I$.
Hence there is $r>0$ with $[0,r]\subseteq I$ such that, with $K=q^{-1}([0,r])$, the products
\[
  P_i=\phi_i(W_i\times[0,r])\qquad(1\leq i\leq m)
\]
are defined, the sets $\operatorname{int}_K P_i$ cover $K$, and $P_i\cap\Xi(A_0\times[0,r])=\varnothing$ for $i\geq2$.
On a sufficiently fine finite triangulation of $K$, assign to each vertex an index $i$ such that $\operatorname{int}_K P_i$ contains its closed star (\lk{proposition.A.11.6}{Proposition\nobreakspace A.11.6\null }).
Define $u_i$ affinely on each simplex by setting $u_i(v)=1$ when the index of $v$ is at most $i$, and $u_i(v)=0$ otherwise.
Then $0=u_0\leq\cdots\leq u_m=1$, and $\supp(u_i-u_{i-1})\subseteq\operatorname{int}_K P_i$ for every $1\leq i\leq m$.
All $u_j\circ\phi_i$ are PL on the compact products $W_i\times[0,r]$.
On $W_i\times[0,r]^2$, the comparison clause of \lk{lemma.12.1.4}{Lemma\nobreakspace 12.1.4\null } gives $C_{ij}\geq0$ with
\[
 \abs{u_j(\phi_i(v,s))-u_j(\phi_i(v,s'))}\leq C_{ij}\abs{s-s'}.
\]
Indeed the two sides before scaling are nonnegative PL functions and the left side vanishes wherever $\abs{s-s'}=0$.
Choose $0<\varepsilon\leq r$ with $\varepsilon C_{ij}<1$ for every $i,j$.

\emph{Step~2: PL isomorphisms $D_{i-1}\cong D_i$ over $[0,\varepsilon]$.}
For $0\leq i\leq m$, consider the compact polyhedron
\[
  D_i=\bigl\{(z,t)\in K\times[0,\varepsilon]:q(z)=\min(t,\varepsilon u_i(z))\bigr\}.
\]
We show that $D_{i-1}\cap(P_i\times[0,\varepsilon])$ and $D_i\cap(P_i\times[0,\varepsilon])$ both project PL homeomorphically onto $W_i\times[0,\varepsilon]$ by $(\phi_i(v,s),t)\mapsto(v,t)$.
For $j\in\{i-1,i\}$, the function $s\mapsto s-\min(t,\varepsilon u_j(\phi_i(v,s)))$ is strictly increasing by the choice of $\varepsilon$, nonpositive at $0$, and nonnegative at $r$.
Hence it has exactly one zero.
Thus each projection is a bijective PL map of compact polyhedra, hence a PL isomorphism (\lk{section*.1247}{Lemma\nobreakspace 11.1.17\null \nobreakspace\textup{{\textup  {(i)}}\null }}).
Matching the two graphs at the same $(v,t)$ gives a PL isomorphism $D_{i-1}\cap(P_i\times[0,\varepsilon])\cong D_i\cap(P_i\times[0,\varepsilon])$.
It is the identity on the frontier of $P_i$, since $u_i=u_{i-1}$ there and the zero is unique.
Outside $\operatorname{int}_K P_i$ the sets $D_{i-1}$ and $D_i$ coincide.
Gluing with the identity gives a PL isomorphism $D_{i-1}\to D_i$ over $t$ preserving $\Phi$ and the label loci of $\lambda$, since it preserves the chart coordinate $v$.

\emph{Step~3: a normalized product $E_0\times[0,\varepsilon]\cong q^{-1}([0,\varepsilon])$.}
Since $u_0=0$ and $u_m=1$, we have $D_0=E_0\times[0,\varepsilon]$, and $D_m$ is the graph of $q$ on $q^{-1}([0,\varepsilon])$.
Composing the isomorphisms of Step~2 gives a PL isomorphism $D_0\to D_m$ over $t$ preserving $\Phi$ and the label loci of $\lambda$, equal to the identity at $t=0$.
Composing with $\pr_K\colon D_m\cong q^{-1}([0,\varepsilon])$ gives a normalized product $G^{+}$ of $q|_{q^{-1}([0,\varepsilon])}$ at $0$.

\emph{Step~4: $G^{+}=\Xi$ on $A_0\times[0,\varepsilon]$.}
Every simplex meeting $\Xi(A_0\times[0,r])$ has all its vertices of index $1$, since $P_i\cap\Xi(A_0\times[0,r])=\varnothing$ for $i\geq2$.
Hence $u_1=\cdots=u_m=1$ on $\Xi(A_0\times[0,r])$.
For $x\in A_0$ and $t\in[0,\varepsilon]$, the chart $\phi_1=\Xi$ matches $(x,t)\in D_0$ with $(\Xi(x,t),t)\in D_1$, because $q(\Xi(x,t))=t=\min(t,\varepsilon u_1(\Xi(x,t)))$.
The isomorphisms $D_{i-1}\to D_i$ with $i\geq2$ are the identity outside $\operatorname{int}_K P_i$, hence on these points.
Thus $G^{+}(x,t)=\Xi(x,t)$.
If $0$ is not the left endpoint of $I$, applying Steps~1--4 to $-q$ and $(x,t)\mapsto\Xi(x,-t)$ around $A_0$ gives, for some $\varepsilon_->0$ with $[-\varepsilon_-,0]\subseteq I$, a normalized product on $[-\varepsilon_-,0]$ equal to $\Xi$ on $A_0\times[-\varepsilon_-,0]$.

\emph{Step~5: a normalized product over $I$.}
Fix $c\in I$.
The map $\Theta(-,c)\colon O_*\xrightarrow{\cong}O\cap E_c$ is a PL homeomorphism preserving $\Phi$ and the label loci of $\lambda$, so
\[
  \Theta^{(c)}\colon(O\cap E_c)\times I\xrightarrow{\;\cong\;}O,
  \qquad
  \Theta^{(c)}(y,t)=\Theta\bigl(\Theta(-,c)^{-1}(y),t\bigr),
\]
is a prescribed product of $q$ at $c$ around the compact subpolyhedron $A_c=\Theta(A\times\{c\})$ (\lk{definition.12.1.3}{Definition\nobreakspace 12.1.3\null }).
Steps~1--4 at $c$ with $\Xi=\Theta^{(c)}$ and $A_0=A_c$, together with their reversal, give a relatively open interval $J\ni c$ in $I$ and a product $T\colon E_c\times J\xrightarrow{\cong}q^{-1}(J)$ over $J$ preserving $\Phi$ and the label loci of $\lambda$, with $T(y,c)=y$ and, for every $x\in A$ and every $t\in J$, $T(\Theta(x,c),t)=\Theta(x,t)$.
Choose a finite subdivision $a=s_0<\cdots<s_N=b$ such that, for each $1\leq j\leq N$, $[s_{j-1},s_j]$ lies in such an interval $J_j\ni c_j$ with product $T^{(j)}\colon E_{c_j}\times J_j\xrightarrow{\cong}q^{-1}(J_j)$, and write $T^{(j)}_t=T^{(j)}(-,t)$.
Set $F_a=\id_{E_a}$ and define $F_t\colon E_a\xrightarrow{\cong}E_t$ inductively for $j=0,\ldots,N-1$ by
\[
  F_t=T^{(j+1)}_t\circ\bigl(T^{(j+1)}_{s_j}\bigr)^{-1}\circ F_{s_j}
  \qquad\bigl(t\in[s_j,s_{j+1}]\bigr).
\]
These PL maps and their inverses agree at every $s_j$ and glue (\lk{proposition.A.11.2}{Proposition\nobreakspace A.11.2\null }) to a normalized product $F\colon E_a\times I\xrightarrow{\cong}E$ at $a$.
We verify by induction on $j\in\{0,\ldots,N-1\}$ that, for every $x\in A$ and every $t\in[s_j,s_{j+1}]$, $F_t(\Theta(x,a))=\Theta(x,t)$.
For every $x\in A$, we have $F_{s_0}(\Theta(x,a))=F_a(\Theta(x,a))=\Theta(x,a)$.
Given $0\leq j<N$ and $x\in A$ satisfying the induction hypothesis $F_{s_j}(\Theta(x,a))=\Theta(x,s_j)$, the property of $T^{(j+1)}$ yields $(T^{(j+1)}_{s_j})^{-1}(\Theta(x,s_j))=\Theta(x,c_{j+1})$, and hence, for every $t\in[s_j,s_{j+1}]$, $F_t(\Theta(x,a))=T^{(j+1)}_t(\Theta(x,c_{j+1}))=\Theta(x,t)$.
Setting $G(y,t)=F(F_{t_*}^{-1}(y),t)$ yields a normalized product $G\colon E_{t_*}\times I\xrightarrow{\cong}E$ at $t_*$.
For every $x\in A$, we have $F_{t_*}(\Theta(x,a))=\Theta(x,t_*)=x$, so for every $t\in I$, $G(x,t)=F(\Theta(x,a),t)=\Theta(x,t)$.
\end{proof}

\begin{definition}[PL contractible polyhedra]
\label{def:ehres-pl-contractible}
A nonempty compact polyhedron $B$ is \emph{PL contractible} to $b_*\in B$ if there exists a PL map $H\colon B\times[0,1]\to B$ such that, for every $b\in B$, $H(b,0)=b_*$ and $H(b,1)=b$.
\end{definition}

\begin{theorem}[The PL Ehresmann Theorem]
\label{thm:ehres-isotopy}
Assume \lk{hypothesis.12.1.8}{Hypothesis\nobreakspace 12.1.8\null }, and let $B$ be PL contractible to $b_*\in B$ (\lk{definition.12.1.11}{Definition\nobreakspace 12.1.11\null }).
Then every prescribed product of $q$ at $b_*$ (\lk{definition.12.1.3}{Definition\nobreakspace 12.1.3\null }) extends to a normalized product $G\colon E_{b_*}\times B\xrightarrow{\cong}E$ (\lk{definition.12.1.2}{Definition\nobreakspace 12.1.2\null }).
In particular, taking the empty prescribed product, a normalized product of $q$ at $b_*$ exists.
\end{theorem}
\begin{proof}[prf:ehres-isotopy]
Let $H\colon B\times[0,1]\to B$ be a PL contraction of $B$ to $b_*$ (\lk{definition.12.1.11}{Definition\nobreakspace 12.1.11\null }). Form $\pi\colon H^*E\to[0,1]$ as in \lk{construction.12.1.7}{Construction\nobreakspace 12.1.7\null } with $X=B$. It is proper and has local products preserving $(\Phi,\pr_B)$ and the label loci of $\widetilde\lambda$ (\lk{lemma.12.1.9}{Lemma\nobreakspace 12.1.9\null }).
Here $H_0^*E\cong E_{b_*}\times B$ and $H_1^*E\cong E$.
A prescribed product $\Theta\colon O_*\times B\xrightarrow{\cong}O\subseteq E$ around a compact subpolyhedron $A\subseteq O_*\subseteq E_{b_*}$ induces the prescribed product $((x,b),s)\mapsto(\Theta(x,H(b,s)),b,s)$ of $\pi$ at $0$ around $A\times B$.
By \lk{proposition.12.1.10}{Proposition\nobreakspace 12.1.10\null } at $s=0$, this product extends to a normalized product $(H_0^*E)\times[0,1]\xrightarrow{\cong}H^*E$. Evaluating at $s=1$ gives a PL homeomorphism $G^{(0)}\colon E_{b_*}\times B\xrightarrow{\cong}E$ over $B$ preserving $\Phi$ and the label loci of $\lambda$, with $G^{(0)}=\Theta$ on $A\times B$.
The PL automorphism $g=G^{(0)}(-,b_*)$ of $E_{b_*}$ fixes $A$ pointwise.
Hence $G(x,b)=G^{(0)}(g^{-1}(x),b)$ is a normalized product at $b_*$ extending $\Theta$.
\end{proof}

\begin{remark}[Relation to the literature]
\label{rem:ehres-literature}
For closed PL submersions with compact fibres, Siebenmann gives PL bundle charts over neighbourhoods in the base \cite[{Corollary~6.14, p.~152}]{Sie72}.
His proof uses Union Lemma~6.9 \cite[{p.~150}]{Sie72}.
Siebenmann asserts respectful PL isotopy extension for suitable families in \cite[{\S6.7, p.~149}]{Sie72} and uses it as a hypothesis in the respectful union lemma \cite[{Complement~6.10, p.~150}]{Sie72}.
G\'omez L\'opez constructs a PL family of maps for which the set of parameters whose map has $0$ as a regular value is not open \cite[{\S1.2}]{GL25a}, and reports knowing no published proof of respectful PL isotopy extension \cite[{\S1.3}]{GL25a}.
\end{remark}

\endgroup 

\part{The Moduli Theorems}
\begingroup 
\nn{}

\chapter{Flagged-stratified \texorpdfstring{$\R^n$}{R\textasciicircum n} and pasting families}\label{chap:flfam-pasting-families}

Flagged-stratified partitions are defined by triangulations, rows, the frontier condition and piecewise open-skeleton submersion, with no conicality assumption (\lk{definition.13.2.25}{Definition\nobreakspace 13.2.25\null }).
The Flag Structure Theorem proves that they are conically-PL and admit row charts (\lk{theorem.13.4.38}{Theorem\nobreakspace 13.4.38\null }, \lk{theorem.13.4.41}{Theorem\nobreakspace 13.4.41\null }).
The frontier condition is necessary (\lk{counterexample.13.4.43}{Counterexample\nobreakspace 13.4.43\null }).
Every geometric globe $\GlobeR{j}{n}$ is a compact pasting diagram (\lk{proposition.13.7.4}{Proposition\nobreakspace 13.7.4\null }).
Every compact pasting family is an escape family: $\Past(\FlagR{n}\times\DSt{k}\times P)\subseteq\Past^+(\FlagR{n}\times\DSt{k}\times P)$ (\lk{theorem.13.10.4}{Theorem\nobreakspace 13.10.4\null }).
Row-preserving base change makes compact pasting families and escape families bisimplicial sets (\lk{theorem.13.9.1}{Theorem\nobreakspace 13.9.1\null }).
Their realizations in the parameter direction give $\PastR{n}\subseteq\PastR[+]{n}$ (\lk{definition.13.9.5}{Definition\nobreakspace 13.9.5\null }).
Interior restriction gives the bijection $\Norm_{n,k}^{\geq r}(P)\cong\Past^{\geq r}(\FlagR{n}\times\DSt{k}\times P)$ and identifies collar profiles with end restrictions (\lk{theorem.13.8.11}{Theorem\nobreakspace 13.8.11\null }, \lk{proposition.13.8.13}{Proposition\nobreakspace 13.8.13\null }).
The boundary restriction $\Norm_{n,k}^{\geq r}\to\ProfOp_{n,k}^{\geq r}$ is a Kan fibration between Kan complexes, and the profile space computes the homotopy limit of the normal face families (\lk{theorem.13.11.21}{Theorem\nobreakspace 13.11.21\null }, \lk{corollary.13.11.22}{Corollary\nobreakspace 13.11.22\null }).

\needspace{5\baselineskip}
This chapter relies on \lk{section.A.9}{Section\nobreakspace A.9\null } and \lk{section.A.11}{Section\nobreakspace A.11\null } of the literature appendix.

\section{Auxiliary simplicial results}\label{sec:flfam-simplicial-sources}

Part~III resolves moduli spaces of pasting families by admissible slicing partitions with open validity domains in parameter simplices (\lk{definition.14.1.5}{Definition\nobreakspace 14.1.5\null }), and assembles boundary profiles as finite inverse limits.
The first relies on \lk{theorem.14.1.6}{Theorem\nobreakspace 14.1.6\null } and the finite relative lifting test \lk{lemma.14.1.4}{Lemma\nobreakspace 14.1.4\null }; the second relies on \lk{theorem.13.1.3}{Theorem\nobreakspace 13.1.3\null }.
Strong partitions are reached by relative deformation, and collar widths and nested box partitions are chosen uniformly over a parameter simplex.

\begin{proposition}[Pullbacks along Kan fibrations]
\label{src:flfam-kan-pullbacks}
For every span $X\to Z\xleftarrow{p}Y$ with $p$ a Kan fibration, $X\times_ZY\to X$ is a Kan fibration. In particular $X\times_ZY$ is Kan when $X$ is Kan. The pullback square is homotopy cartesian in $\sSet$, by the fibration case of \cite[{II, Remark~8.17, p.~131}]{GJ09}.
\end{proposition}
\begin{proof}[prf:flfam-kan-pullbacks]
Kan fibrations are closed under pullback and composition \cite[{II, Corollary~1.3(2), p.~68}]{GJ09}.
Hence $X\times_ZY\to X$ is a Kan fibration, and so is its composite with $X\to\Delta^0$ when $X$ is Kan.
For the last claim, apply \lk{proposition.A.9.19}{Proposition\nobreakspace A.9.19\null } with $Y\xrightarrow{\id}Y\xrightarrow{p}Z$ in the proper model category of \lk{proposition.A.9.11}{Proposition\nobreakspace A.9.11\null }.
\end{proof}

\needspace{7\baselineskip}
\begin{lemma}[Pullbacks along Kan fibrations are pullbacks in $\Spa$]
\label{lem:flfam-kan-pullback-realization}
For every span $X\to Z\xleftarrow{p}Y$ in $\sSet$ such that $p$ is a Kan fibration, the strict pullback square
\[
  \dg{145}{93.52536pt}{26.4186pt}{26.4186pt}
\]
realizes to a pullback square in $\Spa$.
\end{lemma}
\begin{proof}[prf:flfam-kan-pullback-realization]
The square is homotopy cartesian by \lk{proposition.13.1.1}{Proposition\nobreakspace 13.1.1\null }. The realization--singular equivalence of \lk{proposition.A.9.9}{Proposition\nobreakspace A.9.9\null } carries a homotopy pullback of simplicial sets to a pullback in $\Spa$.
\end{proof}

\begin{theorem}[Limits of finite inverse diagrams]
\label{thm:flfam-inverse-limits}
Let $\mathcal I$ be a finite category equipped with a degree function $\deg\colon\ob\mathcal I\to\Z_{\geq0}$ strictly decreasing along every nonidentity arrow.
Let $X\colon\mathcal I\to\sSet$ be a diagram of Kan complexes such that for every $i\in\ob\mathcal I$ the matching map
\[
  X_i\longrightarrow M_i X,
  \qquad
  M_i X=\lim_{(i\to j)\neq\id_i}X_j,
\]
indexed by the full subcategory $\mathcal M_i\hookrightarrow i/\mathcal I$ on the nonidentity arrows out of $i$, is a Kan fibration.
Then:
\begin{enumerate}[label=\textup{(\roman*)}]
  \item\ilb{item:flfam-inverse-limits-strict-compute-derived} $\lim_{\mathcal I}X$ is a Kan complex and its strict evaluation cone represents the derived limit of $X$ in $\Spa$;
  \item\ilb{item:flfam-inverse-limits-restriction-closed-subcategories-fibration} for every full subcategory $\mathcal I'\hookrightarrow\mathcal I$ closed under targets of outgoing arrows, the restriction map $\lim_{\mathcal I}X\to\lim_{\mathcal I'}X$ is a Kan fibration;
  \item\ilb{item:flfam-inverse-limits-objectwise-equivalences-induce-equivalences} every natural objectwise weak equivalence $X\to Y$ between two such diagrams induces a weak equivalence $\lim_{\mathcal I}X\to\lim_{\mathcal I}Y$.
\end{enumerate}
\end{theorem}
\begin{proof}[prf:flfam-inverse-limits]
Starting with $\mathcal I'$, add the remaining objects in order of increasing degree, passing at each step from a full target-closed subcategory $\mathcal J$ to the full subcategory $\mathcal J\cup\{i\}$. All nonidentity arrows out of $i$ land in $\mathcal J$, and no arrow out of $\mathcal J$ lands at $i$. The strict limit over $\mathcal J\cup\{i\}$ is therefore $\lim_{\mathcal J}X\times_{M_iX}X_i$. The restriction from this pullback to $\lim_{\mathcal J}X$ is a Kan fibration because $X_i\to M_iX$ is one. Composing the restriction maps proves~\lk{section*.1361}{\textup{{\textup  {(ii)}}\null }}; taking $\mathcal I'=\varnothing$ gives Kan fibrancy of $\lim_{\mathcal I}X$.

Order the objects of $\mathcal I^{\op}$ by increasing degree, breaking ties arbitrarily. Its nonidentity arrows go from earlier to later objects, so $X$ is injectively fibrant by \lk{proposition.A.9.15}{Proposition\nobreakspace A.9.15\null }. The strict evaluation cone is a homotopy limit cone by \lk{proposition.A.9.16}{Proposition\nobreakspace A.9.16\null } and represents a limit in $\Spa$ by \lk{proposition.A.9.17}{Proposition\nobreakspace A.9.17\null }. This proves~\lk{section*.1360}{\textup{{\textup  {(i)}}\null }}. Objectwise equivalences of diagrams in $\Spa$ induce equivalences of their limits, giving~\lk{section*.1362}{\textup{{\textup  {(iii)}}\null }}.
\end{proof}

\section{PL flag homeomorphisms and flagged-stratified families}\label{sec:flfam-definitions}

\begin{notation}[Trailing projections and the coordinate flag]
\label{not:flfam-trailing-projection}
For $n\geq0$ and $0\leq d\leq n$, write $\last_d\colon\R^n\to\R^d$, $x\mapsto(x_{n-d+1},\ldots,x_n)$, for the projection onto the last $d$ coordinates, with $\R^0=\{0\}$ and $\last_0$ constant.
Write $\FlagR{n}$ for $\R^n$ equipped with its coordinate flag $(\last_d\colon\R^n\to\R^d)_{0\leq d\leq n}$.
\end{notation}

\begin{notation}[Open boxes]
\label{not:flfam-open-box}
For $n\geq0$, an \emph{open box} in $\R^n$ is a product $\Omega=\prod_{i=1}^n I_i\subseteq\R^n$ of $n$ nonempty open intervals, with $\Omega=\R^0$ for $n=0$; examples are $\R^n$, $(-1,1)^n$, and $(0,1)^n$.
\end{notation}

\begin{definition}[PL flag isomorphisms and homeomorphisms]
\label{def:flfam-flag-homeomorphisms}
Let $n\geq1$, let $B$ be a polyhedron (\lk{definition.11.1.6}{Definition\nobreakspace 11.1.6\null }), and let $\Omega=\prod_{i=1}^n I_i\subseteq\R^n$ be an open box (\lk{notation.13.2.2}{Notation\nobreakspace 13.2.2\null }).
A \emph{PL flag isomorphism over $B$} is a PL map $\Phi\colon\R^n\times B\to\Omega\times B$ with $\pr_B\circ\Phi=\pr_B$, of upper-triangular form
\[
  \Phi(x,b)=\bigl(\Phi_1(x_1,\ldots,x_n,b),\;\Phi_2(x_2,\ldots,x_n,b),\;\ldots,\;\Phi_n(x_n,b),\;b\bigr),
\]
such that for every $1\leq i\leq n$ and every $(x_{i+1},\ldots,x_n,b)\in\R^{n-i}\times B$, the map
\[
  x_i\longmapsto\Phi_i(x_i,x_{i+1},\ldots,x_n,b)
\]
is strictly increasing.
We call $\Phi$ a PL flag isomorphism \emph{onto} its image $\Phi(\R^n\times B)$.
For $1\leq d\leq n$, the \emph{$d$-th suffix} of $\Phi$ is the map
\begin{equations*}[c]
  \Phi^{(d)}\colon\R^d\times B\longrightarrow\last_d(\Omega)\times B,\\
  \Phi^{(d)}(x_{n-d+1},\ldots,x_n,b)=\bigl(\Phi_{n-d+1}(x_{n-d+1},\ldots,x_n,b),\ldots,\Phi_n(x_n,b),b\bigr),
\end{equations*}
so that $(\last_d\times\id_B)\circ\Phi=\Phi^{(d)}\circ(\last_d\times\id_B)$ (\lk{notation.13.2.1}{Notation\nobreakspace 13.2.1\null }); put $\Phi^{(0)}=\id_B$.
When $B=\{\bullet\}$, call $\Phi\colon\R^n\to\Omega$ a \emph{PL flag embedding}.
When $\Omega=\R^n$ and $\Phi$ is surjective, call $\Phi$ a \emph{PL flag homeomorphism} of $\R^n\times B$ over $B$; when moreover $B=\{\bullet\}$, call $\Phi$ a \emph{PL flag homeomorphism} of $\R^n$.
\end{definition}

\begin{definition}[Orientation-preserving PL maps]
\label{def:flfam-orientation-preserving}
Let $d\geq0$, and let $V\subseteq\R^d$ be open.
A PL map $f\colon\R^d\to V$ is \emph{orientation-preserving} if there is a locally finite geometric triangulation of $\R^d$ such that $f$ is affine on every simplex and, for every $d$-simplex $\sigma$, the linear part of $f|_\sigma$ has positive determinant.
\end{definition}

\begin{remark}[Reflections are not flag homeomorphisms]
\label{rem:flfam-reflections}
For $1\leq j\leq n$, let $r_j$ be the reflection of $\R^n$ negating $x_j$.
It is upper triangular but not a PL flag homeomorphism (\lk{definition.13.2.3}{Definition\nobreakspace 13.2.3\null }).
For $n\geq2$, neither is $r_1r_2$, although $r_1r_2$ is orientation-preserving (\lk{definition.13.2.4}{Definition\nobreakspace 13.2.4\null }).
\end{remark}

\begin{lemma}[PL flag isomorphisms are the maps with orientation-preserving suffixes]
\label{lem:flfam-flag-isomorphism-criterion}
Let $n\geq1$, let $B$ be a polyhedron, let $\Omega\subseteq\R^n$ be an open box (\lk{notation.13.2.2}{Notation\nobreakspace 13.2.2\null }), and let $\Phi\colon\R^n\times B\to\Omega\times B$ be a PL map with $\pr_B\circ\Phi=\pr_B$.
For $b\in B$, write $\Phi_b=\pr_{\R^n}\circ\Phi(-,b)\colon\R^n\to\Omega$.
Then $\Phi$ is a PL flag isomorphism over $B$ (\lk{definition.13.2.3}{Definition\nobreakspace 13.2.3\null }) if and only if for every $b\in B$ and every $1\leq d\leq n$ there is an orientation-preserving PL map $\Phi_b^{(d)}\colon\R^d\to\last_d(\Omega)$ (\lk{definition.13.2.4}{Definition\nobreakspace 13.2.4\null }) with $\last_d\circ\Phi_b=\Phi_b^{(d)}\circ\last_d$ (\lk{notation.13.2.1}{Notation\nobreakspace 13.2.1\null }).
Each such $\Phi_b^{(d)}$ is injective.
\end{lemma}
\begin{proof}[prf:flfam-flag-isomorphism-criterion]
Both conditions are fibrewise, so it suffices to treat $B=\{\bullet\}$ and $\phi=\Phi_\bullet\colon\R^n\to\Omega$.

\emph{Forward implication.}
If $\phi$ is a PL flag embedding, set $\phi^{(d)}(x_{n-d+1},\ldots,x_n)=(\phi_{n-d+1},\ldots,\phi_n)$.
On every $d$-simplex $\sigma\subseteq\R^d$ on which $\phi^{(d)}$ is affine, its linear part $A$ is upper triangular.
Picking $y\in\relint(\sigma)$ and $t>0$ with $y+te_r\in\sigma$ ($1\leq r\leq d$), strict increase gives $A_{rr}=(\phi^{(d)}_r(y+te_r)-\phi^{(d)}_r(y))/t>0$, so $\det A=\prod_{r=1}^d A_{rr}>0$.

\emph{Converse.}
Suppose each $\phi^{(d)}\colon\R^d\to\last_d(\Omega)$ is orientation-preserving PL with $\last_d\circ\phi=\phi^{(d)}\circ\last_d$.
Then $\phi_i$ depends only on $(x_i,\ldots,x_n)$, and $\phi^{(d)}(t,z)=(\phi_{n-d+1}(t,z),\phi^{(d-1)}(z))$ for $d\geq2$.
We prove by induction on $d=1,\ldots,n$ the claim: for $i=n-d+1$ and every $z\in\R^{d-1}$, the map $t\mapsto\phi_i(t,z)$ is strictly increasing (which also makes $\phi^{(d)}$ injective).
Refine a locally finite triangulation of $\R^d$ making $\phi^{(d)}$ affine with the prism pullback of one on $\R^{d-1}$ making $\phi^{(d-1)}$ affine (\lk{proposition.A.11.13}{Proposition\nobreakspace A.11.13\null }).
On every $d$-simplex $\sigma$, $\last_{d-1}^{\R^d}(\sigma)$ lies in a $(d-1)$-simplex of the base triangulation, so $\det D\phi^{(d)}=(\partial\phi_i/\partial x_i)\det D\phi^{(d-1)}$ ($\det D\phi^{(0)}=1$), forcing $\partial\phi_i/\partial x_i>0$.
Given $z\in\R^{d-1}$ and $t_1<t_2$, the closed $d$-simplices meet $[t_1,t_2]\times\{z\}$ in finitely many closed intervals or points, partitioning $[t_1,t_2]$ as $t_1=s_0<\cdots<s_m=t_2$ with each $[s_{r-1},s_r]\times\{z\}$ in one $d$-simplex $\sigma_r$.
Let $\lambda_r>0$ be the value of $\partial\phi_i/\partial x_i$ on $\sigma_r$.
Summing $\phi_i(s_r,z)-\phi_i(s_{r-1},z)=\lambda_r(s_r-s_{r-1})>0$ gives $\phi_i(t_2,z)>\phi_i(t_1,z)$.
\end{proof}

\begin{lemma}[PL flag isomorphisms are open embeddings with flag inverses]
\label{lem:flfam-flag-isomorphism-inverse}
Let $n\geq1$, let $B$ be a polyhedron, let $\Omega\subseteq\R^n$ be an open box (\lk{notation.13.2.2}{Notation\nobreakspace 13.2.2\null }), and let $\Phi\colon\R^n\times B\to\Omega\times B$ be a PL flag isomorphism over $B$ with image $U$ (\lk{definition.13.2.3}{Definition\nobreakspace 13.2.3\null }).
Then $U$ is open in $\Omega\times B$ and $\Phi\colon\R^n\times B\to U$ is a PL homeomorphism.
Its inverse $\Phi^{-1}\colon U\to\R^n\times B$ is upper triangular and strictly increasing in each coordinate on every fibre, and for every $1\leq d\leq n$ the suffix $\Phi^{(d)}\colon\R^d\times B\xrightarrow{\cong}(\last_d\times\id_B)(U)$ is a PL flag isomorphism over $B$.
\end{lemma}
\begin{proof}[prf:flfam-flag-isomorphism-inverse]
We induct on $n\geq1$.
If $n\geq2$, by the induction hypothesis $\Phi^{(n-1)}\colon\R^{n-1}\times B\to U'=(\last_{n-1}\times\id_B)(U)$ has open image $U'\subseteq\last_{n-1}(\Omega)\times B$ and a strictly increasing upper-triangular PL inverse $\Psi'$.
If $n=1$, put $U'=B$ and $\Psi'=\id_B$.
Write $\Omega=\prod_{i=1}^n I_i$, set $B'=U'$, and define $f\colon\R\times B'\to I_1$ by $f(x_1,b')=\Phi_1(x_1,\Psi'(b'))$; then $f$ is PL and strictly increasing in $x_1$.
For $b'\in B'$, set $a_+(b')=\sup_{m\geq1}f(m,b')$ and $a_-(b')=\inf_{m\geq1}f(-m,b')$.
Then $x_1\mapsto f(x_1,b')$ maps $\R$ onto $(a_-(b'),a_+(b'))\subseteq I_1$, $a_+$ is lower semicontinuous, and $a_-$ is upper semicontinuous.
Hence the set
\[
  U_1=\bigl\{(y_1,b')\in I_1\times B':a_-(b')<y_1<a_+(b')\bigr\}
\]
is open in $I_1\times B'$.

Set $F(x_1,b')=(f(x_1,b'),b')$.
Near every $(x_{1,0},b'_0)\in\R\times B'$, pick $x_-<x_{1,0}<x_+$ and a compact polyhedral neighbourhood $K\subseteq B'$ of $b'_0$, and put
\[
  N=\bigl\{(y_1,b')\in U_1:b'\in\operatorname{int}_{B'}(K),\ f(x_-,b')<y_1<f(x_+,b')\bigr\}.
\]
Then $F$ maps $[x_-,x_+]\times K$ bijectively onto a closed compact subpolyhedron containing the open neighbourhood $N$ of $F(x_{1,0},b'_0)$ in $U_1$, and this restriction has a PL inverse by \lk{section*.1248}{Lemma\nobreakspace 11.1.17\null \nobreakspace\textup{{\textup  {(ii)}}\null }}.
Thus $F^{-1}\colon U_1\to\R\times B'$ is continuous, so $F\colon\R\times B'\to U_1$ is a homeomorphism.
Choose triangulations $(J_1,t_1)$ of $\R\times B'$ and $(L,u)$ of $I_1\times B'$ making $F\colon\R\times B'\to I_1\times B'$ simplexwise affine (\lk{definition.11.1.7}{Definition\nobreakspace 11.1.7\null }), and choose a locally finite triangulation $(J_2,t_2)$ of the open subset $U_1\subseteq I_1\times B'$ whose closed simplices are affine subsimplices of simplices of $(L,u)$ (\lk{lemma.11.1.15}{Lemma\nobreakspace 11.1.15\null }, \lk{definition.11.1.16}{Definition\nobreakspace 11.1.16\null }).
For each $\sigma\in J_1$, the compact image $F(t_1(\Delta^\sigma))\subseteq U_1$ lies in a single simplex of $(L,u)$ and meets only finitely many simplices of $J_2$ (\lk{lemma.11.1.5}{Lemma\nobreakspace 11.1.5\null }); cutting $\Delta^\sigma$ by their nonempty affine preimages and subdividing without new vertices under a global total vertex order (\lk{proposition.A.11.5}{Proposition\nobreakspace A.11.5\null }, \lk{proposition.A.11.13}{Proposition\nobreakspace A.11.13\null }) refines $(J_1,t_1)$ so that $t_2^{-1}F$ is simplexwise affine into $J_2$.
Hence $F\colon\R\times B'\to U_1$ is a PL homeomorphism (\lk{definition.11.1.7}{Definition\nobreakspace 11.1.7\null }), so $F^{-1}\colon U_1\to\R\times B'$ is PL (\lk{section*.1247}{Lemma\nobreakspace 11.1.17\null \nobreakspace\textup{{\textup  {(i)}}\null }}) and strictly increasing in $y_1$.
Since $\Phi=F\circ(\id_\R\times\Phi^{(n-1)})$, the image $U=U_1$ is open in $\Omega\times B$, and the inverse $\Phi^{-1}=(\id_\R\times\Psi')\circ F^{-1}$ is PL, upper triangular, and strictly increasing in each coordinate on every fibre.
For every $1\leq d\leq n$, $\Phi^{(d)}$ is a PL flag isomorphism onto $(\last_d\times\id_B)(U)$, by the induction hypothesis applied to $\Phi^{(n-1)}$ when $d<n$.
\end{proof}

\begin{corollary}[PL flag homeomorphisms form a group]
\label{cor:flfam-flag-homeomorphism-group}
Let $n\geq1$ and let $B$ be a polyhedron.
The PL flag homeomorphisms of $\R^n\times B$ over $B$ (\lk{definition.13.2.3}{Definition\nobreakspace 13.2.3\null }) form a group under composition.
\end{corollary}
\begin{proof}[prf:flfam-flag-homeomorphism-group]
Let $\Phi$ and $\Psi$ be PL flag homeomorphisms of $\R^n\times B$ over $B$.
Then $\Phi\circ\Psi$ is a PL bijection of $\R^n\times B$ over $B$ with $i$th coordinate
\[
  (\Phi\circ\Psi)_i(x,b)=\Phi_i\bigl(\Psi_i(x_i,\ldots,x_n,b),\ldots,\Psi_n(x_n,b),b\bigr).
\]
It depends only on $(x_i,\ldots,x_n,b)$, and it is strictly increasing in $x_i$ because $\Psi_i$ is strictly increasing in $x_i$, $\Phi_i$ is strictly increasing in its first argument, and $\Psi_{i+1},\ldots,\Psi_n$ do not depend on $x_i$.
Hence $\Phi\circ\Psi$ is a PL flag homeomorphism.
By \lk{lemma.13.2.7}{Lemma\nobreakspace 13.2.7\null }, $\Phi^{-1}$ is a PL bijection of $\R^n\times B$ over $B$, upper triangular and strictly increasing in each coordinate, hence a PL flag homeomorphism.
The identity is a PL flag homeomorphism.
\end{proof}

\begin{definition}[Component pullbacks]
\label{def:flfam-component-pullback}
For a continuous map $f\colon Y\to Z$ and a partition $\mathcal P$ of $Z$, the \emph{component pullback} $f^*\mathcal P$ is the partition of $Y$ into the connected components of the nonempty sets $f^{-1}(S)$ ($S\in\mathcal P$).
When $f$ is a homeomorphism, write $f_*=(f^{-1})^*$.
For a subset $W\subseteq Z$, write $\mathcal P|_W$ for the component pullback of $\mathcal P$ along the inclusion $W\hookrightarrow Z$.
\end{definition}

\begin{notation}[Products of partitions]
\label{not:flfam-partition-product}
For partitions $\mathcal P$ of $Z$ and $\mathcal Q$ of $Z'$, write
\[
  \mathcal P\times\mathcal Q=\{S\times T:S\in\mathcal P,\ T\in\mathcal Q\}.
\]
A space $X$ written without a partition carries the partition $\{X\}$ if $X\neq\varnothing$, and $\varnothing$ if $X=\varnothing$ (compare \lk{definition.11.2.1}{Definition\nobreakspace 11.2.1\null }).
\end{notation}

\begin{definition}[Substratifications]
\label{def:flfam-substratification}
Let $M\in\PLStrat$.
A \emph{substratification} of $M$ is a partition $E$ of the underlying space of $M$ into nonempty connected subsets, each contained in a single stratum of $M$, which with the PL structure of $M$ and frontier order $A\leq A'\iff A\subseteq\overline{A'}$ defines an object of $\PLStrat$ (\lk{definition.11.2.26}{Definition\nobreakspace 11.2.26\null }).
\end{definition}

\begin{hypothesis}[Substratifications over a directed simplex]
\label{hyp:flfam-box-substratification}
Let $n,k\geq0$, let $P$ be a parameter polytope (\lk{definition.11.2.39}{Definition\nobreakspace 11.2.39\null }), and put $B=\DSt{k}\times P\in\PLStrat$ (\lk{lemma.11.2.40}{Lemma\nobreakspace 11.2.40\null }, \lk{lemma.11.4.7}{Lemma\nobreakspace 11.4.7\null }), whose strata are the rows $B_j=\Row_j^k\times P$ for $0\leq j\leq k$.
Let $\Omega\subseteq\R^n$ be an open box (\lk{notation.13.2.2}{Notation\nobreakspace 13.2.2\null }), let $U\subseteq\Omega\times B$ be open, and let $E$ be a substratification of $(\Omega\times B)|_U$ (\lk{definition.13.2.11}{Definition\nobreakspace 13.2.11\null }, \lk{lemma.11.2.36}{Lemma\nobreakspace 11.2.36\null }).
For each row $S=B_j$, write $E_S=E|_{U\cap(\Omega\times S)}\in\PLStrat$ (\lk{lemma.11.2.42}{Lemma\nobreakspace 11.2.42\null }).
\end{hypothesis}

\begin{definition}[Relative spatial dimension and dimension thresholds]
\label{def:flfam-relative-dimension}
Let $n\geq0$, let $S$ be a nonempty connected PL manifold with boundary, and let $\mathcal E$ be a triangulated partition of an open subset $U\subseteq\R^n\times S$ (\lk{definition.11.2.5}{Definition\nobreakspace 11.2.5\null }).
The \emph{relative spatial dimension} of a piece $A\in\mathcal E$ is $\dim A-\dim S$.
For a partition $E$ of an open subset of $\Omega\times\DSt{k}\times P$ whose pieces lie in single rows and whose row restrictions $E_S$ are triangulated partitions, and for $0\leq r\leq n$, $E$ has \emph{dimension threshold $r$} if every piece of $E_S$ over every row $S$ has relative spatial dimension at least $r$.
For a substratification as in \lk{hypothesis.13.2.12}{Hypothesis\nobreakspace 13.2.12\null }, the strata of $E_S$ form such a triangulated partition, and $\dim A$ is the dimension of the PL manifold $A$ (\lk{section*.1296}{Proposition\nobreakspace 11.2.31\null \nobreakspace\textup{{\textup  {(i)}}\null }}).
\end{definition}

\begin{notation}[Relative skeleta]
\label{not:escfam-skeleta}
Let $\Omega$, $B=\DSt{k}\times P$, and its rows $B_j$ be as in \lk{hypothesis.13.2.12}{Hypothesis\nobreakspace 13.2.12\null }.
Let $E$ be a partition of an open subset $U\subseteq\Omega\times B$ whose pieces lie in single rows and whose row restrictions $E_S$ are triangulated partitions; substratifications and flagged-stratified partitions (\lk{definition.13.2.25}{Definition\nobreakspace 13.2.25\null }) are examples.
For a row $S$, write $a(A)$ for the relative spatial dimension of a piece $A\in E_S$ (\lk{definition.13.2.13}{Definition\nobreakspace 13.2.13\null }).
For every row $S=B_j$ ($0\leq j\leq k$) and every integer $d$, write:
\begin{enumerate}[label=\textup{(\arabic*)}]
  \item\ilb{item:flfam-relative-skeleta-open} $E_S^{\geq d}=\bigcup\{A\in E_S:a(A)\geq d\}$;
  \item\ilb{item:flfam-relative-skeleta-closed} $E_S^{\leq d}=\bigcup\{A\in E_S:a(A)\leq d\}$ and $E^{\leq d}=\bigcup_{j=0}^k E_{B_j}^{\leq d}$.
\end{enumerate}
When $k=0$, identify $\DSt{0}\times P$ with $P$ and write $E^{\geq d}=E_P^{\geq d}$ and $E^{\leq d}=E_P^{\leq d}$.
For a triangulated partition $\mathcal E$ of an open subset of $\R^n\times S$ over a nonempty connected PL manifold with boundary $S$, write $\mathcal E^{\geq d}$ and $\mathcal E^{\leq d}$ for the same unions over the single row $S$.
For a row-refining triangulated partition $\mathcal E$ as in \lk{notation.13.2.22}{Notation\nobreakspace 13.2.22\null }, write $\mathcal E_S^{\geq d}$ and $\mathcal E_S^{\leq d}$ for the unions over one row $S$, and $\mathcal E^{\geq d}$ and $\mathcal E^{\leq d}$ for their unions over all rows.
\end{notation}

\begin{lemma}[Relative skeleta in extreme degrees]
\label{lem:flfam-extreme-skeleta}
Let $E$ be a partition of an open set $U$ as in \lk{notation.13.2.14}{Notation\nobreakspace 13.2.14\null }.
For every $d\geq n$, $E^{\leq d}=U$.
Moreover, $E^{\leq-1}=\varnothing$ if and only if every piece of $E$ has nonnegative relative spatial dimension, and then, for every $d<0$, $E^{\leq d}=\varnothing$.
\end{lemma}
\begin{proof}[prf:flfam-extreme-skeleta]
Let $A$ be a piece of $E$ over a row $S$.
Since $S$ is a PL manifold with boundary, $\R^n\times S$ has local dimension $n+\dim S$ at every point (\lk{lemma.11.1.10}{Lemma\nobreakspace 11.1.10\null }).
Hence $\dim A\leq n+\dim S$ (\lk{definition.11.5.2}{Definition\nobreakspace 11.5.2\null }), so $a(A)\leq n$, which proves the first claim.
The second holds because relative spatial dimensions are integers and, for every $d<0$, $E^{\leq d}\subseteq E^{\leq-1}$.
\end{proof}

\begin{definition}[Row charts]
\label{def:flfam-row-chart}
Let $n\geq0$, let $S$ be a polyhedron, let $\mathcal E$ be a partition of an open subset $U\subseteq\R^n\times S$ into connected sets, let $A\in\mathcal E$, and let $e\in A$.
For $0\leq a\leq n$, a \emph{row chart} of $\mathcal E$ at $e$ of spatial dimension $a$ is a cone chart
\[
  \varphi\colon V\times\Cone(L)\xrightarrow{\;\cong\;}W
\]
in the splitting $\R^n\times S=\R^{n-a}\times(\R^a\times S)$ (\lk{definition.11.2.44}{Definition\nobreakspace 11.2.44\null }).
Here $W\subseteq U$ is an open neighbourhood of $e$ with the partition $\mathcal E|_W$, $V\subseteq\R^a\times S$ is connected and relatively open, and $L\in\PLStrat$ is compact. The chart satisfies
\[
  \varphi(V\times\{0\})=A\cap W.
\]
\end{definition}

\begin{lemma}[The spatial dimension of a row chart is the relative spatial dimension]
\label{lem:flfam-row-chart-dimension}
Let $n\geq0$, let $S$ be a polyhedron that is a nonempty connected PL manifold with boundary, let $U\subseteq\R^n\times S$ be open, and let $\mathcal E$ be a triangulated partition of $U$ (\lk{definition.11.2.5}{Definition\nobreakspace 11.2.5\null }) admitting a row chart at every point (\lk{definition.13.2.16}{Definition\nobreakspace 13.2.16\null }).
Then every piece $A\in\mathcal E$ is a PL manifold with boundary of pure dimension $\dim A$, every row chart at a point of $A$ has spatial dimension $a=\dim A-\dim S$, and $(\last_a,\pr_S)|_A\colon A\to\R^a\times S$ is a local PL homeomorphism onto open subsets of $\R^a\times S$.
\end{lemma}
\begin{proof}[prf:flfam-row-chart-dimension]
Let $A\in\mathcal E$, let $e\in A$, and let $\varphi\colon V\times\Cone(L)\xrightarrow{\cong}W$ be a row chart at $e$ of spatial dimension $a$.
Then $A\cap W=\varphi(V\times\{0\})$, and $(\last_a,\pr_S)|_{A\cap W}$ is inverse to the PL homeomorphism $v\mapsto\varphi(v,0)$ from $V$.
Because $V$ is relatively open in the PL manifold with boundary $\R^a\times S$, near $e$ the piece $A$ is a PL manifold with boundary of dimension $a+\dim S$ on which $(\last_a,\pr_S)$ is a local PL homeomorphism onto an open subset of $\R^a\times S$.
Hence the local dimension of $A$ is locally constant, therefore constant on the connected set $A$.
In a triangulation of $U$ compatible with $\mathcal E$, $A$ is a union of open simplices of dimension at most this local dimension, at least one of which has dimension equal to it (\lk{definition.11.5.2}{Definition\nobreakspace 11.5.2\null }, \lk{lemma.11.1.10}{Lemma\nobreakspace 11.1.10\null }), so this local dimension equals $\dim A$ and $a=\dim A-\dim S$.
\end{proof}

\begin{definition}[Open-skeleton submersions]
\label{def:flfam-open-skeleton-submersion}
Assume \lk{hypothesis.13.2.12}{Hypothesis\nobreakspace 13.2.12\null } with $n\geq1$.
Say that $E$ satisfies \emph{open-skeleton submersion} if, for every row $S=B_j$ ($0\leq j\leq k$), one has $E_S^{\geq0}=E_S$, and for every $0\leq d\leq n$, the union $E_S^{\geq d}$ (\lk{notation.13.2.14}{Notation\nobreakspace 13.2.14\null }) is open in $E_S$ and the projection
\[
  (\last_d,\pr_B)\colon E_S^{\geq d}\longrightarrow\last_d(\Omega)\times S
\]
is locally stratified PL trivial (\lk{notation.13.2.1}{Notation\nobreakspace 13.2.1\null }): every point of $E_S^{\geq d}$ has an open neighbourhood $O\subseteq E_S^{\geq d}$ admitting a connected relatively open $V\subseteq\last_d(\Omega)\times S$, an object $F\in\plStrat$, and a stratified PL isomorphism $\varphi\colon V\times F\xrightarrow{\cong}E_S|_O$ with $(\last_d,\pr_B)\circ\varphi=\pr_V$.
\end{definition}

\begin{definition}[Piecewise open-skeleton submersion]
\label{def:flfam-naive-open-skeleton-submersion}
Let $n\geq0$, let $S$ be a nonempty connected PL manifold with boundary, let $\Omega\subseteq\R^n$ be an open box (\lk{notation.13.2.2}{Notation\nobreakspace 13.2.2\null }), let $U\subseteq\Omega\times S$ be open, and let $\mathcal E$ be a triangulated partition of $U$ (\lk{definition.11.2.5}{Definition\nobreakspace 11.2.5\null }).
Say that $\mathcal E$ satisfies \emph{piecewise open-skeleton submersion} if every piece of $\mathcal E$ has relative spatial dimension at least $0$ (\lk{definition.13.2.13}{Definition\nobreakspace 13.2.13\null }) and, for every $0\leq d\leq n$:
\begin{enumerate}[label=\textup{(\roman*)}]
  \item\ilb{item:flfam-naive-open-skeleton-submersion-open} $\mathcal E^{\geq d}$ (\lk{notation.13.2.14}{Notation\nobreakspace 13.2.14\null }) is open in $U$;
  \item\ilb{item:flfam-naive-open-skeleton-submersion-trivial} every point of $\mathcal E^{\geq d}$ has an open neighbourhood $O\subseteq\mathcal E^{\geq d}$ admitting a connected relatively open $V\subseteq\last_d(\Omega)\times S$, a triangulated partition $(F,\mathcal F)$, and a piecewise isomorphism $\varphi\colon(V\times F,\{V\times F_q\}_{F_q\in\mathcal F})\xrightarrow{\cong}(O,\mathcal E|_O)$ with $(\last_d,\pr_S)\circ\varphi=\pr_V$ (\lk{notation.13.2.1}{Notation\nobreakspace 13.2.1\null }).
\end{enumerate}
\end{definition}

\begin{lemma}[Single-row equivalence of piecewise submersions, row charts, and conical open-skeleton submersions]
\label{lem:flfam-single-row-equiv-proto}
Let $n\geq0$, let $S$ be a polyhedron that is a nonempty connected PL manifold with boundary, let $\Omega\subseteq\R^n$ be an open box (\lk{notation.13.2.2}{Notation\nobreakspace 13.2.2\null }), let $U\subseteq\Omega\times S$ be open, and let $\mathcal E$ be a triangulated partition of $U$ (\lk{definition.11.2.5}{Definition\nobreakspace 11.2.5\null }).
The following three conditions are equivalent:
\begin{enumerate}[label=\textup{(\roman*)}]
  \item\ilb{item:flfam-single-row-equiv-piecewise}
    $\mathcal E$ satisfies piecewise open-skeleton submersion (\lk{definition.13.2.19}{Definition\nobreakspace 13.2.19\null }).
  \item\ilb{item:flfam-single-row-equiv-row-charts}
    Every point $e\in A\in\mathcal E$ admits a row chart of $\mathcal E$ at $e$ over $S$ (\lk{definition.13.2.16}{Definition\nobreakspace 13.2.16\null }); its spatial dimension is then $a(A)=\dim A-\dim S\in\{0,\ldots,n\}$ (\lk{lemma.13.2.17}{Lemma\nobreakspace 13.2.17\null }).
  \item\ilb{item:flfam-single-row-equiv-conical}
    $(U,\mathcal E)\in\PLStrat$, $\mathcal E^{\geq0}=U$, and for every $0\leq d\leq n$ the union $\mathcal E^{\geq d}$ is open in $U$ and $(\last_d,\pr_S)\colon\mathcal E^{\geq d}\to\last_d(\Omega)\times S$ is locally stratified PL trivial (matching \lk{definition.13.2.18}{Definition\nobreakspace 13.2.18\null } when $n\geq1$, and asserting every piece is open in $U$ when $n=0$).
\end{enumerate}
\end{lemma}
\begin{proof}[prf:flfam-single-row-equiv-proto]
\emph{\lk{section*.1373}{\textup{{\textup  {(i)}}\null }}$\;\Rightarrow\;$\lk{section*.1374}{\textup{{\textup  {(ii)}}\null }}.}
Fix $e\in A\in\mathcal E$, with $a=a(A)=\dim A-\dim S\in\{0,\ldots,n\}$.
By~\lk{section*.1373}{\textup{{\textup  {(i)}}\null }} in degree $d=a$, there exist an open neighbourhood $O\subseteq\mathcal E^{\geq a}$ of $e$ (open in $U$), a connected relatively open subset $V\subseteq\last_a(\Omega)\times S$, a triangulated partition $(F,\mathcal F)$, and a piecewise isomorphism
\[
  \phi\colon\bigl(V\times F,\{V\times F_q\}_{F_q\in\mathcal F}\bigr)\xrightarrow{\;\cong\;}(O,\mathcal E|_O),
  \qquad
  (\last_a,\pr_S)\circ\phi=\pr_V,
\]
with $\phi^{-1}(e)=(v_0,f_0)$.
Since $V$ is a connected PL manifold with boundary of dimension $a+\dim S=\dim A$, the local-triviality criterion \lk{proposition.11.5.11}{Proposition\nobreakspace 11.5.11\null } holds at every point of $U$, giving $(U,\mathcal E)\in\PLStrat$ (and hence every point of $U$ is conical by \lk{corollary.11.5.7}{Corollary\nobreakspace 11.5.7\null }).
Applying \lk{lemma.11.5.10}{Lemma\nobreakspace 11.5.10\null } to $(O,V,(F,\mathcal F),\phi)$ at $e$ yields $\{f_0\}\in\mathcal F$, a compact link $L\in\PLStrat$ (\lk{lemma.11.5.5}{Lemma\nobreakspace 11.5.5\null }), an open neighbourhood $N\subseteq F$ of $f_0$, and a PL homeomorphism $\psi\colon\Cone_{<1}(L)\xrightarrow{\cong}N$ sending $0\mapsto f_0$ and matching noncentral radial pieces $\psi((0,1)L_q)$ with pieces of $\mathcal F|_N$ of dimension at least $1$.
Re-expanding $\Cone_{<1}(L)\simeq_{\PL}\Cone(L)$ (\lk{section*.1283}{Lemma\nobreakspace 11.2.24\null \nobreakspace\textup{{\textup  {(i)}}\null }}, \lk{section*.1284}{Lemma\nobreakspace 11.2.24\null \nobreakspace\textup{{\textup  {(ii)}}\null }}) gives a PL homeomorphism $\varphi=\phi\circ(\id_V\times(\psi\circ\operatorname{sh}_1))\colon V\times\Cone(L)\xrightarrow{\cong}W=\phi(V\times N)$ over $(\last_a,\pr_S)$.
Every noncentral radial piece has dimension at least $\dim V+1>\dim A$ and therefore cannot belong to $A$, forcing $\varphi(V\times\{0\})=A\cap W$.
Hence $\varphi$ is a row chart at $e$ of spatial dimension $a$ (including $n=0$, where $L=\varnothing$ and every piece is open in $U$).

\emph{\lk{section*.1374}{\textup{{\textup  {(ii)}}\null }}$\;\Rightarrow\;$\lk{section*.1375}{\textup{{\textup  {(iii)}}\null }}.}
For every row chart $\varphi\colon V\times\Cone(L)\xrightarrow{\cong}W$ at $e\in A$, we have $V\times\Cone(L)\in\PLStrat$ (\lk{lemma.11.2.38}{Lemma\nobreakspace 11.2.38\null }, \lk{lemma.11.2.37}{Lemma\nobreakspace 11.2.37\null }), so $(U,\mathcal E)\in\PLStrat$ by \lk{lemma.11.3.11}{Lemma\nobreakspace 11.3.11\null }.
By \lk{lemma.13.2.17}{Lemma\nobreakspace 13.2.17\null }, $a=a(A)=\dim A-\dim S\in\{0,\ldots,n\}$ (so $\mathcal E^{\geq0}=U$) and every noncentral piece meeting $W$ has relative spatial dimension $a+1+\dim L_q>a$.
Thus $W\subseteq\mathcal E^{\geq d}$ whenever $a\geq d$, making $\mathcal E^{\geq d}$ open in $U$.
For $0\leq d\leq a$, shrinking $V$ around $(\last_a e,\pr_S e)$ to a product $V_1\times V_2\subseteq\R^{a-d}\times(\last_d(\Omega)\times S)$ ($V_1$ an open box, $V_2$ connected relatively open) and absorbing $V_1$ into the conically-PL fibre $V_1\times\Cone(L)\in\PLStrat$ (\lk{lemma.11.2.37}{Lemma\nobreakspace 11.2.37\null }) produces a stratified PL local trivialization over $(\last_d,\pr_S)$.

\emph{\lk{section*.1375}{\textup{{\textup  {(iii)}}\null }}$\;\Rightarrow\;$\lk{section*.1373}{\textup{{\textup  {(i)}}\null }}.}
Under~\lk{section*.1375}{\textup{{\textup  {(iii)}}\null }}, every stratum of $(U,\mathcal E)\in\PLStrat$ is a PL manifold with boundary whose manifold dimension equals its polyhedral dimension (\lk{section*.1296}{Proposition\nobreakspace 11.2.31\null \nobreakspace\textup{{\textup  {(i)}}\null }}, \lk{definition.11.2.5}{Definition\nobreakspace 11.2.5\null }), and every stratified PL isomorphism $V\times F\xrightarrow{\cong}\mathcal E|_O$ is a piecewise isomorphism of triangulated partitions (\lk{definition.13.2.19}{Definition\nobreakspace 13.2.19\null }).
\end{proof}

\begin{notation}[Directed cones]
\label{not:flfam-directed-cones}
Write $\DCone_k=\R_{\geq0}^k$ ($\DCone_0=\{0\}$), stratified into the rows $(\DCone_k)_0=\{0\}$ and $(\DCone_k)_j=\{\beta\in\R_{\geq0}^k:\beta_j>0,\ \beta_r=0\text{ for }r>j\}$ ($1\leq j\leq k$).
Write $\DCone_k^{\mathrm{cum}}=\{\alpha\in\R^k:\alpha_1\geq\cdots\geq\alpha_k\geq0\}$ ($\DCone_0^{\mathrm{cum}}=\{0\}$), identified linearly with $\DCone_k$ via $\beta_i=\alpha_i-\alpha_{i+1}$ ($\alpha_{k+1}=0$), with rows $(\DCone_k^{\mathrm{cum}})_0=\{0\}$ and $(\DCone_k^{\mathrm{cum}})_j=\{\alpha\in\DCone_k^{\mathrm{cum}}:\alpha_j>0,\ \alpha_{>j}=0\}$.
\end{notation}

\begin{notation}[Rows and relative spatial dimensions of a row-refining partition]
\label{not:flfam-row-restriction}
Let $n,k\geq0$, let $X\in\{\DCone_k,\DCone_k^{\mathrm{cum}},\DSt{k}\}$ have rows $X_0,\ldots,X_k$ (\lk{notation.13.2.21}{Notation\nobreakspace 13.2.21\null }, \lk{definition.11.4.4}{Definition\nobreakspace 11.4.4\null }), let $P$ be a nonempty closed convex polyhedral set of dimension $p$, and let $\mathcal E$ be a triangulated partition of an open subset $U\subseteq\R^n\times X\times P$ (\lk{definition.11.2.5}{Definition\nobreakspace 11.2.5\null }) each of whose pieces lies in a single row $X_j\times P$.
For every $0\leq j\leq k$, write $U_j=U\cap(\R^n\times X_j\times P)$ and let $\mathcal E_j$ be the set of pieces of $\mathcal E$ contained in $U_j$.
The \emph{relative spatial dimension} of a piece $A\in\mathcal E_j$ is $a(A)=\dim A-j-p$.
For $0\leq r\leq n$, $\mathcal E$ has \emph{dimension threshold $r$} if $a(A)\geq r$ for every $A\in\mathcal E$.
For every integer $d$, the relative $d$-skeleton (\lk{notation.13.2.14}{Notation\nobreakspace 13.2.14\null }) is $\mathcal E^{\leq d}=\bigcup\{A\in\mathcal E:a(A)\leq d\}$.
\end{notation}

\begin{lemma}[Restricting a row-refining triangulated partition to one row]
\label{lem:flfam-row-restriction-triangulated}
In \lk{notation.13.2.22}{Notation\nobreakspace 13.2.22\null }, for every $0\leq j\leq k$, $X_j\times P$ is a connected PL manifold with boundary of dimension $j+p$, $U_j$ is open in $\R^n\times X_j\times P$, and $(U_j,\mathcal E_j)$ is a triangulated partition; in particular, the relative spatial dimension $a(A)=\dim A-j-p$ of \lk{notation.13.2.22}{Notation\nobreakspace 13.2.22\null } coincides with that of \lk{definition.13.2.13}{Definition\nobreakspace 13.2.13\null }.
\end{lemma}
\begin{proof}[prf:flfam-row-restriction-triangulated]
In each case, $X_j=F_j\cap\{y_j>0\}$, where $F_j$ is a closed $j$-dimensional face of $X$ and $y_j$ is a coordinate: $F_j=\{\beta_{>j}=0\}$ and $y_j=\beta_j$ on $\DCone_k$, $F_j=\{\alpha_{>j}=0\}$ and $y_j=\alpha_j$ on $\DCone_k^{\mathrm{cum}}$ (\lk{notation.13.2.21}{Notation\nobreakspace 13.2.21\null }), and $F_j=\{t_{>j}=0\}$ and $y_j=t_j$ on $\DSt{k}$ (\lk{definition.11.4.4}{Definition\nobreakspace 11.4.4\null }).
For $j=0$ on $\DCone_k$ and $\DCone_k^{\mathrm{cum}}$, there is no coordinate $y_0$: there $X_0=F_0=\{0\}$, and we read the condition $y_0>0$ as void.
On $\DSt{k}$, $F_0=\{t_{>0}=0\}$ is the vertex at which $t_0=1$, so again $X_0=F_0$.
Thus $X_j\times P$ is a convex open subset of the closed convex polyhedral set $F_j\times P$ of dimension $j+p$.
Near each of its points, $F_j\times P$ coincides with a linear $(j+p)$-cell (\lk{definition.11.1.36}{Definition\nobreakspace 11.1.36\null }), a PL manifold with boundary (\lk{proposition.A.11.16}{Proposition\nobreakspace A.11.16\null }, \lk{proposition.A.11.15}{Proposition\nobreakspace A.11.15\null }).
Hence $X_j\times P$ is a connected PL manifold with boundary of dimension $j+p$, and $U_j$ is open in $\R^n\times X_j\times P$.

Let $(K,t)$ be a triangulation of $U$ compatible with $\mathcal E$.
Each open simplex lies in a piece, hence in a single row, so $U_j$ is a union of open simplices.
By local finiteness, its closure in $U$ is the union of the corresponding closed simplices, the realization of a subcomplex $K_j$, and lies in the closed set $U\cap(\R^n\times F_j\times P)$.
Hence $U_j=\abs{K_j}\cap\{y_j>0\}$ is open in $\abs{K_j}$ (with $U_0=\abs{K_0}$ for $j=0$ on $\DCone_k$ and $\DCone_k^{\mathrm{cum}}$).
By \lk{lemma.11.1.15}{Lemma\nobreakspace 11.1.15\null }, $U_j$ admits a compatible locally finite triangulation by affine subsimplices of simplices of $K_j$, each of whose open simplices lies in the relative interior of a face of $K_j$ and hence in a single piece of $\mathcal E_j$.
\end{proof}

\begin{definition}[The frontier condition]
\label{def:flfam-frontier-condition}
A partition $\mathcal E$ of a topological space $U$ satisfies the \emph{frontier condition} if for all $A,A'\in\mathcal E$, $A\cap\overline{A'}\neq\varnothing$ implies $A\subseteq\overline{A'}$ (closures in $U$).
\end{definition}

\begin{definition}[Flagged-stratified partitions and families]
\label{def:flfam-flagged-families}
Let $n,k\geq0$, let $P$ be a parameter polytope (\lk{definition.11.2.39}{Definition\nobreakspace 11.2.39\null }), put $B=\DSt{k}\times P$ with rows $B_j=\Row_j^k\times P$, let $\Omega\subseteq\R^n$ be an open box (\lk{notation.13.2.2}{Notation\nobreakspace 13.2.2\null }), and let $U\subseteq\Omega\times B$ be open.
A \emph{flagged-stratified partition} of $U$ is a triangulated partition $E$ of $U$ (\lk{definition.11.2.5}{Definition\nobreakspace 11.2.5\null }) such that:
\begin{enumerate}[label=\textup{(\roman*)}]
  \item\ilb{item:flfam-flagged-families-rows} every piece of $E$ lies in a single row $\Omega\times B_j$;
  \item\ilb{item:flfam-flagged-families-frontier} $E$ satisfies the frontier condition in $U$ (\lk{definition.13.2.24}{Definition\nobreakspace 13.2.24\null });
  \item\ilb{item:flfam-flagged-families-rowwise} for every row $S=B_j$, the row restriction $E_S=\mathcal E_j$ (\lk{notation.13.2.22}{Notation\nobreakspace 13.2.22\null } with $X=\DSt{k}$, \lk{lemma.13.2.23}{Lemma\nobreakspace 13.2.23\null }) satisfies piecewise open-skeleton submersion (\lk{definition.13.2.19}{Definition\nobreakspace 13.2.19\null }).
\end{enumerate}
When $U=\R^n\times B$, call $E$ a \emph{flagged-stratified family} over $B$.
When moreover $k=0$ and $P=\{\bullet\}$, call $E$ a \emph{flagged-stratified partition} of $\FlagR{n}$.
\end{definition}

No conicality is assumed: the flagged-stratified partitions are exactly the substratifications whose row restrictions admit a row chart at every point (\lk{theorem.13.4.41}{Theorem\nobreakspace 13.4.41\null }, \lk{corollary.13.4.44}{Corollary\nobreakspace 13.4.44\null }).
The frontier condition cannot be dropped, already for $n=k=1$ (\lk{counterexample.13.4.43}{Counterexample\nobreakspace 13.4.43\null }).

\section{Component pullbacks and gluing}\label{sec:flfam-pullbacks-gluing}

Component pullbacks (\lk{definition.13.2.9}{Definition\nobreakspace 13.2.9\null }) restrict and base-change partitions.
\lk{lemma.13.3.6}{Lemma\nobreakspace 13.3.6\null } glues objects of $\PLStrat$ along the finite open covers of a compact polyhedron, and along the finite open covers that admit a subordinate cover by closed subpolyhedra.

\begin{definition}[Row-preserving maps]
\label{def:flfam-row-preserving-map}
Let $k,\ell\geq0$, let $P,P'$ be parameter polytopes (\lk{definition.11.2.39}{Definition\nobreakspace 11.2.39\null }), and put $B=\DSt{k}\times P$ and $B'=\DSt{\ell}\times P'$ with rows $B_j=\Row_j^k\times P$ ($0\leq j\leq k$) and $B'_m=\Row_m^\ell\times P'$ ($0\leq m\leq\ell$).
A PL map $g\colon B'\to B$ is \emph{row-preserving} if for every $0\leq m\leq\ell$ there exists $j(m)\in\{0,\ldots,k\}$ with $g(B'_m)\subseteq B_{j(m)}$; write $g_m=g|_{B'_m}$.
\end{definition}

\begin{definition}[Base change of row-refining partitions]
\label{def:flfam-base-change}
Let $g\colon B'\to B$ be a row-preserving PL map (\lk{definition.13.3.1}{Definition\nobreakspace 13.3.1\null }), let $K\subseteq\R^n$, and let $G$ be a partition of $K\times B$ refining the rows of $B$.
The \emph{base change} $g^*G$ is the partition of $K\times B'$ given over each row $B'_m$ ($0\leq m\leq\ell$) by the component pullback $(\id_K\times g_m)^*G$ (\lk{definition.13.2.9}{Definition\nobreakspace 13.2.9\null }).
\end{definition}

\begin{lemma}[Component pullbacks compose and commute with products and base change]
\label{lem:flfam-component-pullbacks}
The component pullback (\lk{definition.13.2.9}{Definition\nobreakspace 13.2.9\null }) and base change (\lk{definition.13.3.2}{Definition\nobreakspace 13.3.2\null }) satisfy the following properties:
\begin{enumerate}[label=\textup{(\roman*)}]
  \item\ilb{item:flfam-component-pullbacks-composition} For continuous maps $f\colon Y\to Z$ and $h\colon Z\to W$ and a partition $\mathcal P$ of $W$, $f^*(h^*\mathcal P)=(h\circ f)^*\mathcal P$.
  \item\ilb{item:flfam-component-pullbacks-products} For a continuous map $f_1\colon Y_1\to Z_1$, a partition $\mathcal P$ of $Z_1$, and a partition $\mathcal Q$ of $Y_2$ into connected sets, $(f_1\times\id_{Y_2})^*(\mathcal P\times\mathcal Q)=f_1^*\mathcal P\times\mathcal Q$ (\lk{notation.13.2.10}{Notation\nobreakspace 13.2.10\null }).
  \item\ilb{item:flfam-component-pullbacks-pullback-piecewise-linear-homeomorphisms} For a homeomorphism $f\colon Y\to Z$ and a partition $\mathcal P$ of $Z$ into connected sets, $f^*\mathcal P=\{f^{-1}(S):S\in\mathcal P\}$.
  If $f$ is a PL homeomorphism of polyhedra and $(Z,\mathcal P)\in\PLStrat$, then $(Y,f^*\mathcal P)\in\PLStrat$ and $f$ is a stratified PL isomorphism.
  \item\ilb{item:flfam-component-pullbacks-commutation-spatial-rowwise-base-changes} For a row-preserving PL map $g\colon B'\to B$ (\lk{definition.13.3.1}{Definition\nobreakspace 13.3.1\null }), a continuous map $h\colon K'\to K$ ($K'\subseteq\R^{n'}$, $K\subseteq\R^n$), and a partition $G$ of $K\times B$ refining rows,
  \[
    (h\times\id_{B'})^*(g^*G)=g^*\bigl((h\times\id_B)^*G\bigr).
  \]
  Moreover, for composable row-preserving PL maps $g_2\colon B''\to B'$ and $g_1\colon B'\to B$,
  \[
    (g_1\circ g_2)^*G=g_2^*(g_1^*G).
  \]
  \item\ilb{item:flfam-component-pullbacks-agreement-conpl} For $g$, $K$, and $G$ as in~\lk{section*.1384}{\textup{{\textup  {(iv)}}\null }}, put $F=(K\times B)\times_BB'$.
  The homeomorphism
  \[
    \gamma\colon K\times B'\xrightarrow{\;\cong\;}F,
    \qquad
    \gamma(x,b')=\bigl((x,g(b')),b'\bigr),
  \]
  carries the pieces of $g^*G$ onto the connected components of the nonempty sets $F\cap(A\times B'_m)$, for $A\in G$ and the rows $B'_m$ of $B'$.
  If $K$ is a polyhedron, then $\gamma$ is a piecewise isomorphism over $B'$ from $(K\times B',g^*G)$ onto the component-refined pullback of $(K\times B,G)$ along $g$, with $B'$ partitioned into its rows (\lk{definition.11.2.43}{Definition\nobreakspace 11.2.43\null }).
\end{enumerate}
\end{lemma}
\begin{proof}[prf:flfam-component-pullbacks]
\emph{Assertion~\lk{section*.1381}{\textup{{\textup  {(i)}}\null }}.}
Every connected component $\Gamma$ of $(h\circ f)^{-1}(S)$ maps into a single connected component $C$ of $h^{-1}(S)$, hence is a component of $f^{-1}(C)$; conversely, a component of $f^{-1}(C)$ lies in a component of $f^{-1}(h^{-1}(S))$ mapping into $C$, hence equals it.

\emph{Assertion~\lk{section*.1382}{\textup{{\textup  {(ii)}}\null }}.}
For $S\in\mathcal P$ and $T\in\mathcal Q$, $(f_1\times\id_{Y_2})^{-1}(S\times T)=f_1^{-1}(S)\times T$ has connected components $\Gamma\times T$ for components $\Gamma$ of $f_1^{-1}(S)$ because $T$ is connected.

\emph{Assertion~\lk{section*.1383}{\textup{{\textup  {(iii)}}\null }}.}
Since $f$ is a homeomorphism, $f^{-1}(S)$ is nonempty and connected for every $S\in\mathcal P$, which proves the formula.

Now let $f$ be PL and $(Z,\mathcal P)\in\PLStrat$.
The strata of $\mathcal P$ are connected (\lk{definition.11.2.26}{Definition\nobreakspace 11.2.26\null }), and $Z$ has a triangulation $(J,t)$ compatible with $\mathcal P$ (\lk{lemma.11.5.3}{Lemma\nobreakspace 11.5.3\null }).
The inverse $f^{-1}\colon Z\to Y$ is PL (\lk{section*.1247}{Lemma\nobreakspace 11.1.17\null \nobreakspace\textup{{\textup  {(i)}}\null }}), so some refinement $(J_1,t_1)$ of $(J,t)$ makes $f^{-1}\circ t_1$ simplexwise affine into a given triangulation of $Y$ (\lk{lemma.11.1.14}{Lemma\nobreakspace 11.1.14\null }).
Then $(J_1,f^{-1}\circ t_1)$ is a triangulation of $Y$ (\lk{definition.11.1.6}{Definition\nobreakspace 11.1.6\null }) compatible with $f^*\mathcal P$ (\lk{lemma.11.5.1}{Lemma\nobreakspace 11.5.1\null }), so $(Y,f^*\mathcal P)$ is a triangulated partition (\lk{definition.11.2.5}{Definition\nobreakspace 11.2.5\null }).
Hence $f^{-1}\colon(Z,\mathcal P)\xrightarrow{\cong}(Y,f^*\mathcal P)$ is a piecewise isomorphism of triangulated partitions (\lk{definition.11.2.1}{Definition\nobreakspace 11.2.1\null }), so \lk{lemma.11.5.4}{Lemma\nobreakspace 11.5.4\null } gives $(Y,f^*\mathcal P)\in\PLStrat$ and makes $f$ a stratified PL isomorphism.

\emph{Assertion~\lk{section*.1384}{\textup{{\textup  {(iv)}}\null }}.}
Each member of $g^*G$ and of $g_1^*G$ lies over a single row, so both identities may be checked over each source row.
Over $B'_m$, the first is~\lk{section*.1381}{\textup{{\textup  {(i)}}\null }} for the two sides of
\[
  (\id_K\times g_m)\circ(h\times\id_{B'_m})=(h\times\id_B)\circ(\id_{K'}\times g_m).
\]
Over a row $S$ of $B''$ with $g_2(S)\subseteq B'_m$, the second is~\lk{section*.1381}{\textup{{\textup  {(i)}}\null }} for the composite of $\id_K\times g_2|_S$ and $\id_K\times g_1|_{B'_m}$.

\emph{Assertion~\lk{section*.1385}{\textup{{\textup  {(v)}}\null }}.}
The inverse of $\gamma$ is $((x,b),b')\mapsto(x,b')$.
For every $A\in G$ and every row $B'_m$,
\[
  \gamma^{-1}\bigl(F\cap(A\times B'_m)\bigr)=(\id_K\times g_m)^{-1}(A),
\]
so $\gamma$ matches the connected components of the two sides, which are the pieces of $g^*G$ over $B'_m$ (\lk{definition.13.3.2}{Definition\nobreakspace 13.3.2\null }).
If $K$ is a polyhedron, the pairing $\gamma$ of $\id_K\times g$ and $\pr_{B'}$ is PL as a map into the closed subpolyhedron $F$ (\lk{lemma.11.1.23}{Lemma\nobreakspace 11.1.23\null }, \lk{lemma.11.1.24}{Lemma\nobreakspace 11.1.24\null }, \lk{definition.11.1.25}{Definition\nobreakspace 11.1.25\null }), hence a PL isomorphism (\lk{section*.1247}{Lemma\nobreakspace 11.1.17\null \nobreakspace\textup{{\textup  {(i)}}\null }}).
\end{proof}

\begin{lemma}[Triangulations glue along finite closed covers]
\label{lem:flfam-triangulation-gluing}
Let $X$ be a polyhedron (\lk{definition.11.1.6}{Definition\nobreakspace 11.1.6\null }), and suppose $X=K_1\cup\cdots\cup K_m$ ($m\geq1$) for closed subpolyhedra $K_1,\ldots,K_m\subseteq X$, with locally finite triangulations $T_1,\ldots,T_m$ of $K_1,\ldots,K_m$ compatible with $X$.
Then $X$ admits a locally finite compatible triangulation $T$ (finite when $X$ is compact) containing $K_1,\ldots,K_m$ as subcomplexes such that, for every $1\leq\alpha\leq m$, $T|_{K_\alpha}$ refines $T_\alpha$.
In particular, every open simplex of $T$ lies in a single open simplex of some $T_\alpha$.
\end{lemma}
\begin{proof}[prf:flfam-triangulation-gluing]
For the simultaneous triangulation theorem, compare \cite[{Addendum~2.12, p.~16}]{RS72} and \lk{proposition.A.11.13}{Proposition\nobreakspace A.11.13\null }.
The case $m=1$ is trivial (with finiteness when $X$ is compact by \lk{lemma.11.1.12}{Lemma\nobreakspace 11.1.12\null }); we treat $m=2$ and then induct on $m$.
For $m=2$, take a common refinement $S$ of triangulations of $X$ containing $K_1$ and $K_2$ as subcomplexes (\lk{definition.11.1.6}{Definition\nobreakspace 11.1.6\null }, \lk{section*.1240}{Lemma\nobreakspace 11.1.13\null \nobreakspace\textup{{\textup  {(i)}}\null }}), so that $K_1$, $K_2$, and $K_1\cap K_2$ are realizations of subcomplexes of $S$.
Replace each $T_\alpha$ ($\alpha=1,2$) by a common locally finite refinement with the restriction $S|_{K_\alpha}$ (\lk{section*.1240}{Lemma\nobreakspace 11.1.13\null \nobreakspace\textup{{\textup  {(i)}}\null }}), so that $K_1\cap K_2$ is a subcomplex of each $T_\alpha$ and every simplex of $T_\alpha$ maps affinely into a simplex of $S$.
Choose a common locally finite refinement $T_{12}$ of $T_1|_{K_1\cap K_2}$ and $T_2|_{K_1\cap K_2}$ and extend $T_{12}$ to locally finite subdivisions $T'_1$ of $T_1$ and $T'_2$ of $T_2$ (\lk{section*.1240}{Lemma\nobreakspace 11.1.13\null \nobreakspace\textup{{\textup  {(i)}}\null }}, \lk{proposition.A.11.13}{Proposition\nobreakspace A.11.13\null }).
Pass to first barycentric subdivisions (\lk{definition.11.1.8}{Definition\nobreakspace 11.1.8\null }, \lk{lemma.11.1.9}{Lemma\nobreakspace 11.1.9\null }).
Then $\sd T_{12}$ is a full subcomplex of $\sd T'_1$ and of $\sd T'_2$, since a chain of simplices of $T'_\alpha$ all lying in $T_{12}$ is a chain of $T_{12}$, and the intersection of the vertex sets of $\sd T'_1$ and $\sd T'_2$ is the vertex set of $\sd T_{12}$.
Hence $T=\sd T'_1\cup_{\sd T_{12}}\sd T'_2$ is a locally finite simplicial complex triangulating $X=K_1\cup K_2$, and every simplex of $T$ maps affinely into a simplex of $T'_\alpha$, hence into a simplex of $S$, so $T$ refines $S$ and is compatible with the PL structure of $X$ (\lk{definition.11.1.6}{Definition\nobreakspace 11.1.6\null }).
Its restriction to $K_\alpha$ is $\sd T'_\alpha$, a subdivision of $T_\alpha$ ($\alpha=1,2$), so every open simplex of $T$ lies in one open simplex of $T_1$ or $T_2$.
For $m\geq3$, the case $m-1$ gives a triangulation $T'$ of $K'=K_1\cup\cdots\cup K_{m-1}$ containing $K_1,\ldots,K_{m-1}$ as subcomplexes such that, for every $\alpha<m$, $T'|_{K_\alpha}$ refines $T_\alpha$.
The case $m=2$ applied to $K'$ and $K_m$ gives $T$ whose restriction to $K'$ subdivides $T'$ and whose restriction to $K_m$ subdivides $T_m$.
A subdivision of $T'$ restricts to a subdivision of every subcomplex of $T'$, so $T$ contains $K_1,\ldots,K_m$ as subcomplexes and, for every $1\leq\alpha\leq m$, $T|_{K_\alpha}$ refines $T_\alpha$.
When $X$ is compact, $T$ is finite by \lk{lemma.11.1.12}{Lemma\nobreakspace 11.1.12\null }.
\end{proof}

\begin{lemma}[Partitions into connected pieces are determined locally]
\label{lem:flfam-partition-uniqueness}
Let $Y$ be a topological space, and let $F,F'$ be partitions of $Y$ into nonempty connected locally connected subsets.
If $F|_{V_\alpha}=F'|_{V_\alpha}$ for every member $V_\alpha$ of an open cover $\{V_\alpha\}$ of $Y$, then $F=F'$.
\end{lemma}
\begin{proof}[prf:flfam-partition-uniqueness]
If $A\in F$ and $A'\in F'$ meet at $x\in V_\alpha$, the connected component of $A\cap V_\alpha$ containing $x$ is open in locally connected $A$ and equals a component of $A'\cap V_\alpha\subseteq A'$.
Hence $A\cap A'$ and $A\setminus A'=\bigcup_{A''\neq A'}(A\cap A'')$ are open in connected $A$, forcing $A\subseteq A'$; exchanging $F$ and $F'$ gives $A'\subseteq A$, hence $A=A'$.
\end{proof}

\begin{lemma}[Objects of $\PLStrat$ glue along finite open covers]
\label{lem:flfam-stratification-gluing}
Let $X$ be a polyhedron (\lk{definition.11.1.6}{Definition\nobreakspace 11.1.6\null }), let $U_1,\ldots,U_m\subseteq X$ ($m\geq1$) be open sets covering $X$, and assume that $X$ is compact or that there exist closed subpolyhedra $K_1\subseteq U_1,\ldots,K_m\subseteq U_m$ of $X$ with $K_1\cup\cdots\cup K_m=X$.
If $F_\alpha\in\PLStrat$ on $U_\alpha$ ($1\leq\alpha\leq m$) satisfy $F_\alpha|_{U_\alpha\cap U_\beta}=F_\beta|_{U_\alpha\cap U_\beta}$ for all $1\leq\alpha,\beta\leq m$, then the equivalence relation $\sim$ generated by lying in one stratum of some $F_\alpha$ partitions $X$ into the unique $F\in\PLStrat$ with $F|_{U_\alpha}=F_\alpha$ for every $1\leq\alpha\leq m$.
\end{lemma}
\begin{proof}[prf:flfam-stratification-gluing]
When $X$ is compact, iterated barycentric subdivision yields closed subcomplexes $K_\alpha\subseteq U_\alpha$ ($1\leq\alpha\leq m$) covering $X$ (\lk{proposition.A.11.6}{Proposition\nobreakspace A.11.6\null }).
Let $F$ be the partition of $X$ into $\sim$-classes; each $C\in F$ is nonempty and connected.
If $S_\alpha\in F_\alpha$ meets $S_\beta\in F_\beta$, then $S_\alpha\cap S_\beta$ contains a stratum $T$ of $F_\alpha|_{U_\alpha\cap U_\beta}=F_\beta|_{U_\alpha\cap U_\beta}$, open in both PL manifolds with boundary $S_\alpha$ and $S_\beta$ (\lk{section*.1296}{Proposition\nobreakspace 11.2.31\null \nobreakspace\textup{{\textup  {(i)}}\null }}), so $\dim S_\alpha=\dim T=\dim S_\beta$.
All strata of $F_1,\ldots,F_m$ in a single class $C\in F$ therefore share one dimension; by local finiteness and frontier separation of equal-dimension strata (\lk{section*.1297}{Proposition\nobreakspace 11.2.31\null \nobreakspace\textup{{\textup  {(ii)}}\null }}), each $S\in F_\alpha$ inside $C$ is clopen in $C\cap U_\alpha$, giving $F|_{U_\alpha}=F_\alpha$.
Because the inclusion $U_\alpha\hookrightarrow X$ is PL (\lk{lemma.11.1.15}{Lemma\nobreakspace 11.1.15\null }, \lk{definition.11.1.16}{Definition\nobreakspace 11.1.16\null }), each $K_\alpha$ is a closed subpolyhedron of $U_\alpha$ (\lk{lemma.11.1.24}{Lemma\nobreakspace 11.1.24\null }); taking a common refinement of a compatible triangulation of $F_\alpha$ with a triangulation of $U_\alpha$ containing $K_\alpha$ as a subcomplex (\lk{section*.1240}{Lemma\nobreakspace 11.1.13\null \nobreakspace\textup{{\textup  {(i)}}\null }}) restricts to a compatible locally finite triangulation $T_\alpha$ of $K_\alpha$.
By \lk{lemma.13.3.4}{Lemma\nobreakspace 13.3.4\null }, $T_1,\ldots,T_m$ glue to a locally finite triangulation of $X$ compatible with $F$.
Every point of $X$ lies in some $U_\alpha$ and has a basic conical chart for $F_\alpha=F|_{U_\alpha}$ (\lk{definition.11.2.26}{Definition\nobreakspace 11.2.26\null }); hence $F\in\PLStrat$ by \lk{lemma.11.3.11}{Lemma\nobreakspace 11.3.11\null }.
Uniqueness follows from \lk{lemma.13.3.5}{Lemma\nobreakspace 13.3.5\null } and \lk{section*.1296}{Proposition\nobreakspace 11.2.31\null \nobreakspace\textup{{\textup  {(i)}}\null }}.
\end{proof}

\section{Local products and conicality across rows}\label{sec:flfam-tails-hc}

Near a point of a stratum of relative spatial dimension $a$, a coordinate-flag row germ is a product $H\colon F\times V\xrightarrow{\cong}W$ over a relatively open $V\subseteq\R^a\times P$, and its directed coordinate factors through $F$ (\lk{theorem.13.4.39}{Theorem\nobreakspace 13.4.39\null }).
Every flagged-stratified partition is conically-PL (\lk{theorem.13.4.41}{Theorem\nobreakspace 13.4.41\null }).
The flagged-stratified partitions are the substratifications with row charts (\lk{corollary.13.4.44}{Corollary\nobreakspace 13.4.44\null }).

\begin{definition}[Cumulative heights]
\label{def:flfam-row-data}
On the standardly stratified $k$-simplex $\DSt{k}$ (\lk{definition.11.4.4}{Definition\nobreakspace 11.4.4\null }), the \emph{cumulative heights} are the affine functions
\[
  T_i(t)=\sum_{r=i}^k t_r\qquad(0\leq i\leq k),
  \qquad T_{k+1}(t)=0.
\]
\end{definition}

\begin{lemma}[Cumulative heights are affine coordinates on $\Delta^k$]
\label{lem:flfam-cumulative-heights}
On $\DSt{k}$, the cumulative heights (\lk{definition.13.4.1}{Definition\nobreakspace 13.4.1\null }) satisfy $1=T_0(t)\geq T_1(t)\geq\cdots\geq T_k(t)\geq T_{k+1}(t)=0$ and $t_i=T_i(t)-T_{i+1}(t)$ ($0\leq i\leq k$).
Hence $t\mapsto(T_1(t),\ldots,T_k(t))$ is an affine isomorphism of $\Delta^k$ onto $\{T\in\R^k:1\geq T_1\geq\cdots\geq T_k\geq0\}$.
For $0\leq j\leq k$,
\[
  \Row_j^k=\bigl\{t\in\Delta^k:T_j(t)>0,\ T_{j+1}(t)=0\bigr\}.
\]
\end{lemma}
\begin{proof}[prf:flfam-cumulative-heights]
Since $t\in\Delta^k$, we have $T_0(t)=\sum_{r=0}^k t_r=1$ and $T_i(t)-T_{i+1}(t)=t_i\geq0$.
Conversely, every $T\in\R^k$ with $1\geq T_1\geq\cdots\geq T_k\geq0$ is the image of the point $t\in\Delta^k$ with $t_i=T_i-T_{i+1}$, where $T_0=1$ and $T_{k+1}=0$.
Since all $t_r\geq0$, we have $T_{j+1}(t)=0$ if and only if, for every $i>j$, $t_i=0$, and then $T_j(t)=t_j$.
Hence the displayed set is $\Row_j^k$ (\lk{definition.11.4.4}{Definition\nobreakspace 11.4.4\null }).
\end{proof}

\begin{convention}[Cumulative coordinates]
\label{conv:flfam-cumulative-coordinates}
For $k\geq0$, we identify $\Delta^k$ with $\{T=(T_1,\ldots,T_k)\in\R^k:1\geq T_1\geq\cdots\geq T_k\geq0\}$, a point when $k=0$, by the affine isomorphism $t\mapsto(T_1(t),\ldots,T_k(t))$ of \lk{lemma.13.4.2}{Lemma\nobreakspace 13.4.2\null }.
\end{convention}

\begin{lemma}[Directed cones near the origin]
\label{lem:flfam-directed-cones-near-zero}
Let $k\geq0$, and put $\DCone_k^{<1}=\{\beta\in\DCone_k:\norm{\beta}_1<1\}$ (\lk{notation.13.2.21}{Notation\nobreakspace 13.2.21\null }).
Under the linear identification $\DCone_k\cong\DCone_k^{\mathrm{cum}}$, we have $\norm{\beta}_1=\sum_{r=1}^k\beta_r=\alpha_1$ (with $\alpha_1=0$ when $k=0$).
The affine map $\beta\colon\{t_0>0\}\to\DCone_k^{<1}$, $t\mapsto(t_1,\ldots,t_k)$, is a stratified PL isomorphism from the open subset $\{t_0>0\}$ of $\DSt{k}$ onto $\DCone_k^{<1}$ with $\beta(\Row_j^k\cap\{t_0>0\})=(\DCone_k)_j\cap\DCone_k^{<1}$ for every $0\leq j\leq k$.
Composed with $\DCone_k\cong\DCone_k^{\mathrm{cum}}$, it becomes $t\mapsto(T_1,\ldots,T_k)$ in cumulative coordinates (\lk{definition.13.4.1}{Definition\nobreakspace 13.4.1\null }, \lk{lemma.13.4.2}{Lemma\nobreakspace 13.4.2\null }), onto $\{\alpha\in\DCone_k^{\mathrm{cum}}:\alpha_1<1\}$.
In particular, both open subsets lie in $\PLStrat$.
\end{lemma}
\begin{proof}[prf:flfam-directed-cones-near-zero]
For $k=0$ both sides are a point and $\norm{0}_1=0$.
For $k\geq1$, under $\beta_i=\alpha_i-\alpha_{i+1}$ with $\alpha_{k+1}=0$ (\lk{notation.13.2.21}{Notation\nobreakspace 13.2.21\null }), telescoping gives $\sum_{r=1}^k\beta_r=\alpha_1$.
The inverse of $\beta$ is the restriction of the affine stratified PL isomorphism $w\mapsto(1-\sum_iw_i,w_1,\ldots,w_k)$ of \lk{lemma.11.4.7}{Lemma\nobreakspace 11.4.7\null } to the open subset $\{\sum_iw_i<1\}=\DCone_k^{<1}$, which sends $\{0\}$ onto $\Row_0^k$ and $(0,1)\Row_{j-1}^{k-1}\cap\DCone_k^{<1}$, that is $\{w:w_j>0,\ w_{>j}=0,\ \sum_iw_i<1\}=(\DCone_k)_j\cap\DCone_k^{<1}$, onto $\Row_j^k\cap\{t_0>0\}$.
Composing with $\DCone_k\cong\DCone_k^{\mathrm{cum}}$ sends $\beta=(t_1,\ldots,t_k)$ to $\alpha_i=\sum_{r\geq i}t_r=T_i$.
The open subset $\{t_0>0\}$ of $\DSt{k}\in\PLStrat$ lies in $\PLStrat$ (\lk{lemma.11.2.36}{Lemma\nobreakspace 11.2.36\null }), and so do its PL isomorphic images (\lk{section*.1383}{Lemma\nobreakspace 13.3.3\null \nobreakspace\textup{{\textup  {(iii)}}\null }}).
\end{proof}

For $X\in\{\DCone_k,\DCone_k^{\mathrm{cum}},\DSt{k}\}$, a parameter polytope $P$, an open subset $U\subseteq\R^n\times X\times P$, and $\mathcal E\in\PLStrat$ on $U$ refining the rows $X_j\times P$, the restriction $\mathcal E|_{U\cap(\R^n\times X_j\times P)}$ belongs to $\PLStrat$ by \lk{lemma.11.2.42}{Lemma\nobreakspace 11.2.42\null }.

\begin{definition}[Coordinate-flag row germs]
\label{def:flfam-row-germs}
Let $n,k\geq0$, let $P$ be a parameter polytope of dimension $p$, and let $X\in\{\DCone_k,\DCone_k^{\mathrm{cum}},\DSt{k}\}$ carry its row stratification $X_0,\ldots,X_k$ (\lk{notation.13.2.21}{Notation\nobreakspace 13.2.21\null }).
A \emph{coordinate-flag row germ} of spatial dimension $n$ and directed degree $k$ over $X\times P$ is an object $\mathcal E\in\PLStrat$ on an open subset $U\subseteq\R^n\times X\times P$ refining the rows $X_j\times P$ such that, for every stratum $A$ of $\mathcal E$ over $X_j\times P$:
\begin{enumerate}[label=\textup{(\roman*)}]
  \item\ilb{item:flfam-row-germs-existence-germ-charts} every point of $A$ has a row chart (\lk{definition.13.2.16}{Definition\nobreakspace 13.2.16\null }) of the restriction $\mathcal E|_{U\cap(\R^n\times X_j\times P)}$, with base $S=X_j\times P$.
\end{enumerate}
The row restriction is a triangulated partition (\lk{lemma.11.2.42}{Lemma\nobreakspace 11.2.42\null }, \lk{lemma.11.5.3}{Lemma\nobreakspace 11.5.3\null }), so \lk{lemma.13.2.17}{Lemma\nobreakspace 13.2.17\null } gives $a=\dim A-j-p$ as the spatial dimension of every such chart on $A$ and makes $(\last_a,\pr_S)|_A\colon A\to\R^a\times S$ a local PL homeomorphism.
\end{definition}

\begin{construction}[Row-reduction coordinates]
\label{con:flfam-row-reduction-coordinates}
Let $k\geq0$, let $X\in\{\DSt{k},\DCone_k,\DCone_k^{\mathrm{cum}}\}$ have rows $X_0,\ldots,X_k$ (\lk{notation.13.2.21}{Notation\nobreakspace 13.2.21\null }), and fix $0\leq j\leq k$ and $s_0\in X_j$.
\emph{Row-reduction coordinates} at $s_0$ consist of an open neighbourhood $U_{\mathrm{row}}\subseteq X$ of $s_0$, a polytope $P_{\mathrm{row}}\subseteq\R^j$ ($P_{\mathrm{row}}=\{0\}$ when $j=0$), and an affine map
\[
  \xi=(\xi_{\mathrm{row}},\nu)\colon U_{\mathrm{row}}\longrightarrow P_{\mathrm{row}}\times\DCone_{k-j}
  \qquad\text{or}\qquad
  \xi=(\xi_{\mathrm{row}},\nu)\colon U_{\mathrm{row}}\longrightarrow P_{\mathrm{row}}\times\DCone_{k-j}^{\mathrm{cum}},
\]
chosen as follows; $\nu$ is the \emph{reduced directed coordinate}, and we put $v_0=\xi_{\mathrm{row}}(s_0)$.
\begin{enumerate}[label=\textup{(\arabic*)}]
  \item\ilb{item:flfam-row-reduction-coordinates-near-initial} For $j=0$:
  \begin{enumerate}[label=\textup{(\alph*)}]
    \item on $\DSt{k}$ in barycentric coordinates, $U_{\mathrm{row}}=\{\sum_{r>0}t_r<1\}$ and $\nu(t)=(t_1,\ldots,t_k)\in\DCone_k$;
    \item on $\DSt{k}$ in cumulative coordinates (\lk{definition.13.4.1}{Definition\nobreakspace 13.4.1\null }, \lk{lemma.13.4.2}{Lemma\nobreakspace 13.4.2\null }), $U_{\mathrm{row}}=\{T_1<1\}$ and $\nu(t)=(T_1,\ldots,T_k)\in\DCone_k^{\mathrm{cum}}$;
    \item on $\DCone_k$ and $\DCone_k^{\mathrm{cum}}$, $U_{\mathrm{row}}=X$ and $\nu=\id_X$.
  \end{enumerate}
  \item\ilb{item:flfam-row-reduction-coordinates-positive-cumulative-cone} On $\DCone_k^{\mathrm{cum}}$, for $j\geq1$, $s_0=\alpha_0$, $0<\delta<\alpha_{0,j}$, and $M>\alpha_{0,1}$:
  \begin{equations*}[c]
    U_{\mathrm{row}}=\{\alpha_1<M,\ \alpha_j>\delta,\ \alpha_{j+1}<\delta\},
    \qquad
    \xi(\alpha)=(\alpha_{\leq j},\alpha_{>j}),\\
    P_{\mathrm{row}}=\{\tau\in\DCone_j^{\mathrm{cum}}:M\geq\tau_1\geq\cdots\geq\tau_j\geq\delta\}.
  \end{equations*}
  \item\ilb{item:flfam-row-reduction-coordinates-positive-cumulative-simplex} On $\DSt{k}$ in cumulative coordinates $1=T_0\geq T_1\geq\cdots\geq T_k\geq0$, for $j\geq1$ and $0<\delta<T_j(s_0)$:
  \begin{equations*}[c]
    U_{\mathrm{row}}=\{T_j>\delta,\ T_{j+1}<\delta\},
    \qquad
    \xi(t)=(T_{\leq j},T_{>j}),\\
    P_{\mathrm{row}}=\{\tau\in\DCone_j^{\mathrm{cum}}:1\geq\tau_1\geq\cdots\geq\tau_j\geq\delta\}.
  \end{equations*}
  \item\ilb{item:flfam-row-reduction-coordinates-positive-barycentric-cone} On $\DCone_k$, for $j\geq1$ and $s_0=\beta_0$:
  \begin{equations*}[c]
    U_{\mathrm{row}}=\bigl\{\beta\in\DCone_k:\tfrac12\beta_{0,j}<\beta_j<2\beta_{0,j},\ \beta_r<\beta_{0,r}+1\ (r<j)\bigr\},
    \qquad
    \xi(\beta)=(\beta_{\leq j},\beta_{>j}),\\
    P_{\mathrm{row}}=\bigl\{\beta_{\leq j}\in[0,\infty)^j:\tfrac12\beta_{0,j}\leq\beta_j\leq2\beta_{0,j},\ \beta_r\leq\beta_{0,r}+1\ (r<j)\bigr\}.
  \end{equations*}
  \item\ilb{item:flfam-row-reduction-coordinates-positive-barycentric-simplex} On $\DSt{k}$ in barycentric coordinates, for $j\geq1$ and $0<2\varepsilon<\frac12t_j(s_0)$, eliminating $t_j=1-\sum_{r\neq j}t_r$:
  \begin{equations*}[c]
    U_{\mathrm{row}}=\Bigl\{\sum_{r<j}t_r<1-2\varepsilon,\ \sum_{r>j}t_r<\varepsilon\Bigr\},
    \qquad
    \xi(t)=\bigl((t_0,\ldots,t_{j-1}),t_{>j}\bigr),\\
    P_{\mathrm{row}}=\Bigl\{(t_0,\ldots,t_{j-1})\in[0,\infty)^j:\sum_{r<j}t_r\leq1-2\varepsilon\Bigr\}.
  \end{equations*}
\end{enumerate}
When $j=k$, omit the conditions on $\alpha_{j+1}$ and $T_{j+1}$ in~\lk{section*.1394}{\textup{{\textup  {(2)}}\null }} and~\lk{section*.1395}{\textup{{\textup  {(3)}}\null }}.
\end{construction}

\begin{lemma}[Row-reduction coordinates are affine row-shifting isomorphisms]
\label{lem:flfam-row-reduction}
Let $k\geq0$, let $X\in\{\DSt{k},\DCone_k,\DCone_k^{\mathrm{cum}}\}$ have rows $X_0,\ldots,X_k$, fix $0\leq j\leq k$ and $s_0\in X_j$, and let $U_{\mathrm{row}}$, $P_{\mathrm{row}}$, $\xi=(\xi_{\mathrm{row}},\nu)$, and $v_0$ be row-reduction coordinates at $s_0$ (\lk{construction.13.4.6}{Construction\nobreakspace 13.4.6\null }).
Then $P_{\mathrm{row}}$ is a compact convex $j$-polytope, $U_{\mathrm{row}}\cap X_h=\varnothing$ for $h<j$, and $\xi$ is an affine stratified PL isomorphism of $U_{\mathrm{row}}$ onto an open neighbourhood $U'_{\mathrm{row}}$ of the zero-row point $(v_0,0)$ in $P_{\mathrm{row}}\times\DCone_{k-j}$ (or $P_{\mathrm{row}}\times\DCone_{k-j}^{\mathrm{cum}}$), matching $U_{\mathrm{row}}\cap X_h$ with row $h-j$ for every $j\leq h\leq k$.
\end{lemma}
\begin{proof}[prf:flfam-row-reduction]
In each case of \lk{construction.13.4.6}{Construction\nobreakspace 13.4.6\null }, $P_{\mathrm{row}}$ is bounded, defined by finitely many linear inequalities, and contains a nonempty open subset of $\R^j$, so $\dim P_{\mathrm{row}}=j$.
For $j=0$, $\xi$ is the identity on $\DCone_k$ and $\DCone_k^{\mathrm{cum}}$, and the claim on $\DSt{k}$ is \lk{lemma.13.4.4}{Lemma\nobreakspace 13.4.4\null }.
For $j\geq1$, the strict inequalities on $U_{\mathrm{row}}$ ensure $t_j>0$ (or $T_j>\delta>T_{j+1}$, $\beta_j>0$, $\alpha_j>\delta>\alpha_{j+1}$).
Hence $\xi$ is an affine homeomorphism onto an open subset $U'_{\mathrm{row}}\subseteq P_{\mathrm{row}}\times\DCone_{k-j}$ (or $P_{\mathrm{row}}\times\DCone_{k-j}^{\mathrm{cum}}$) that contains $(v_0,0)$, and it matches $U_{\mathrm{row}}\cap X_h$ with row $h-j$ for every $j\leq h\leq k$.
\end{proof}

\begin{lemma}[Row reduction preserves row germs and relative spatial dimensions]
\label{lem:flfam-row-reduction-germs}
Let $n,k\geq0$, let $P$ be a parameter polytope of dimension $p$, let $X\in\{\DSt{k},\DCone_k,\DCone_k^{\mathrm{cum}}\}$, fix $0\leq j\leq k$ and $s_0\in X_j$, and let $U_{\mathrm{row}}$, $P_{\mathrm{row}}$, $\xi=(\xi_{\mathrm{row}},\nu)$, and $v_0$ be row-reduction coordinates at $s_0$ (\lk{construction.13.4.6}{Construction\nobreakspace 13.4.6\null }).
For every coordinate-flag row germ $\mathcal E$ on an open subset $U\subseteq\R^n\times X\times P$ (\lk{definition.13.4.5}{Definition\nobreakspace 13.4.5\null }) containing $(x_0,s_0,u_0)$, transporting $\mathcal E|_{U\cap(\R^n\times U_{\mathrm{row}}\times P)}$ along $\id_{\R^n}\times\xi\times\id_P$ (reordering factors) yields a degree-$(k-j)$ coordinate-flag row germ $\mathcal E'$ at $(x_0,0,(u_0,v_0))$ over $\DCone_{k-j}\times(P\times P_{\mathrm{row}})$ (or $\DCone_{k-j}^{\mathrm{cum}}\times(P\times P_{\mathrm{row}})$) with unchanged relative spatial dimensions.
\end{lemma}
\begin{proof}[prf:flfam-row-reduction-germs]
By \lk{lemma.13.4.7}{Lemma\nobreakspace 13.4.7\null }, $P\times P_{\mathrm{row}}$ is a parameter polytope of dimension $p+j$, and $\id_{\R^n}\times\xi\times\id_P$ is an affine PL isomorphism onto an open subset of $\R^n\times\DCone_{k-j}\times(P\times P_{\mathrm{row}})$ (or with $\DCone_{k-j}^{\mathrm{cum}}$) sending row $h\geq j$ onto row $h-j$.
The restriction of $\mathcal E$ to $U\cap(\R^n\times U_{\mathrm{row}}\times P)$ belongs to $\PLStrat$ (\lk{lemma.11.2.36}{Lemma\nobreakspace 11.2.36\null }), and so does its transport $\mathcal E'$ (\lk{section*.1383}{Lemma\nobreakspace 13.3.3\null \nobreakspace\textup{{\textup  {(iii)}}\null }}).
The strata of this restriction are open in strata of $\mathcal E$, so they have the same dimension (\lk{lemma.13.2.17}{Lemma\nobreakspace 13.2.17\null }).
Since $a+h+p=a+(h-j)+(p+j)$ for every row $h\geq j$, the transport preserves relative spatial dimensions.

Let $\varphi\colon V\times\Cone(L)\xrightarrow{\cong}W$ be a row chart of $\mathcal E$ of spatial dimension $a$ at a point over $U_{\mathrm{row}}$, and let $V_1\subseteq V$ be a connected relatively open neighbourhood of its base point lying over $U_{\mathrm{row}}$.
For every piece $T$ of $\Cone(L)$, $\varphi(V_1\times T)$ is connected, so $\varphi|_{V_1\times\Cone(L)}$ is a row chart of the restriction (\lk{lemma.11.2.3}{Lemma\nobreakspace 11.2.3\null }).
For $0\leq b\leq n$, put $\Xi_b=\id_{\R^b}\times\xi\times\id_P$, with the factors reordered.
Then $\Xi_n\circ\varphi\circ(\Xi_a^{-1}\times\id_{\Cone(L)})$ is a row chart of $\mathcal E'$ over $\Xi_a(V_1)$ (\lk{definition.13.2.16}{Definition\nobreakspace 13.2.16\null }).
\end{proof}

\begin{lemma}[Absorbing $P_{\mathrm{row}}$ into the fibre of a local product]
\label{lem:flfam-polytope-absorption}
Let $n,k\geq0$, let $P$ be a parameter polytope, let $X\in\{\DSt{k},\DCone_k,\DCone_k^{\mathrm{cum}}\}$, let $s\colon\R^n\times X\times P\to X$ be the projection, fix $0\leq j\leq k$ and $s_0\in X_j$, and let $U_{\mathrm{row}}$, $P_{\mathrm{row}}$, $\xi=(\xi_{\mathrm{row}},\nu)$, and $v_0$ be row-reduction coordinates at $s_0$ (\lk{construction.13.4.6}{Construction\nobreakspace 13.4.6\null }), with $\nu$ taking values in $C=\DCone_{k-j}$ (or $C=\DCone_{k-j}^{\mathrm{cum}}$).
Let $\mathcal E$ be a partition of an open subset $U\subseteq\R^n\times X\times P$ containing $(x_0,s_0,u_0)$, and let $\mathcal E'$ be the transport of $\mathcal E|_{U\cap(\R^n\times U_{\mathrm{row}}\times P)}$ along $\id_{\R^n}\times\xi\times\id_P$ (reordering factors) to an open subset of $\R^n\times C\times(P\times P_{\mathrm{row}})$.
Let $0\leq a\leq n$, let $F'\in\PLStrat$ with a PL map $\sigma'\colon F'\to C$, let $V'\subseteq\R^a\times P\times P_{\mathrm{row}}$ be a relatively open neighbourhood of $(\last_a x_0,u_0,v_0)$, and let $H'\colon F'\times V'\xrightarrow{\cong}\mathcal E'|_{W'}$ be a stratified PL isomorphism onto an open neighbourhood $W'$ of $(x_0,0,(u_0,v_0))$ satisfying $(\last_a x,\pr_P,\pr_{P_{\mathrm{row}}})\circ H'=\pr_{V'}$ and $\pr_C\circ H'=\sigma'\circ\pr_{F'}$.
After shrinking $V'$ to a product $V\times V_{\mathrm{row}}$ of relatively open convex sets $V\subseteq\R^a\times P$ and $V_{\mathrm{row}}\subseteq P_{\mathrm{row}}$, transporting $H'$ back along $(\id_{\R^n}\times\xi\times\id_P)^{-1}$ yields an open neighbourhood $W\subseteq U$ of $(x_0,s_0,u_0)$, an object $F=F'\times V_{\mathrm{row}}\in\PLStrat$, and a stratified PL isomorphism $H\colon F\times V\xrightarrow{\cong}\mathcal E|_W$ satisfying $(\last_a x,\pr_P)\circ H=\pr_V$ and $s\circ H=\sigma_{\mathrm{row}}\circ\pr_F$, where $\sigma_{\mathrm{row}}$ is the PL map
\[
  \sigma_{\mathrm{row}}\colon F\longrightarrow X,
  \qquad
  \sigma_{\mathrm{row}}(f',v)=\xi^{-1}\bigl(v,\sigma'(f')\bigr).
\]
\end{lemma}
\begin{proof}[prf:flfam-polytope-absorption]
By \lk{lemma.13.4.7}{Lemma\nobreakspace 13.4.7\null }, $P_{\mathrm{row}}$ is a compact convex polytope, so its connected relatively open subset $V_{\mathrm{row}}$ is a connected PL manifold with boundary (\lk{lemma.11.2.40}{Lemma\nobreakspace 11.2.40\null }) and $F=F'\times V_{\mathrm{row}}\in\PLStrat$ (\lk{lemma.11.2.37}{Lemma\nobreakspace 11.2.37\null }).
Since $\xi(s)=(v,\nu(s))$ with $v\in P_{\mathrm{row}}$ for $s\in U_{\mathrm{row}}$ and $\xi$ is an affine stratified PL isomorphism onto its image (\lk{lemma.13.4.7}{Lemma\nobreakspace 13.4.7\null }), transporting $H'|_{F'\times V\times V_{\mathrm{row}}}$ back along $(\id_{\R^n}\times\xi\times\id_P)^{-1}$ gives $H\colon F\times V\xrightarrow{\cong}\mathcal E|_W$ with $(\last_a x,\pr_P)\circ H=\pr_V$ and $s\circ H=\sigma_{\mathrm{row}}\circ\pr_F$, because $v$ is the $V_{\mathrm{row}}$-coordinate of $F$ and $\pr_C\circ H'=\sigma'\circ\pr_{F'}$.
The map $\sigma_{\mathrm{row}}$ is PL as the composite of the PL map $(f',v)\mapsto(v,\sigma'(f'))$ with the affine map $\xi^{-1}$.
\end{proof}

\begin{lemma}[Monotonicity of relative spatial dimensions for triangulated partitions]
\label{lem:flfam-naive-row-dimensions}
Let $n,k\geq0$, let $X\in\{\DCone_k,\DCone_k^{\mathrm{cum}},\DSt{k}\}$, let $P$ be a nonempty closed convex polyhedral set of dimension $p$, let $U\subseteq\R^n\times X\times P$ be open, and let $\mathcal E$ be a row-refining triangulated partition of $U$ (\lk{notation.13.2.22}{Notation\nobreakspace 13.2.22\null }).
Let $\pi_{\mathrm{base}}\colon\R^n\times X\times P\to X\times P$ be the projection, and assume that every piece $A'\in\mathcal E$ has relative spatial dimension $a(A')\in[0,n]$ and that $(\last_{a(A')}x,\pi_{\mathrm{base}})|_{A'}$ is locally injective.
\begin{enumerate}[label=\textup{(\roman*)}]
  \item\ilb{item:flfam-naive-row-dimensions-monotone} For all pieces $A,A'\in\mathcal E$, if $A\subseteq\overline{A'}$ (closure in $U$), then $a(A)\leq a(A')$.
  \item\ilb{item:flfam-naive-row-dimensions-closed} If $\mathcal E$ satisfies the frontier condition (\lk{definition.13.2.24}{Definition\nobreakspace 13.2.24\null }), then for every integer $d$, the relative skeleton $\mathcal E^{\leq d}$ (\lk{notation.13.2.14}{Notation\nobreakspace 13.2.14\null }) is closed in $U$.
\end{enumerate}
\end{lemma}
\begin{proof}[prf:flfam-naive-row-dimensions]
\emph{Assertion~\lk{section*.1401}{\textup{{\textup  {(i)}}\null }}.}
Let $A$ lie over $X_i\times P$ and $A'$ over $X_j\times P$, and assume $A\neq A'$.
Take a common refinement of a triangulation of $U$ compatible with $\mathcal E$ and a geometric triangulation of $U$ in ambient Euclidean coordinates (\lk{lemma.11.1.15}{Lemma\nobreakspace 11.1.15\null }, \lk{section*.1240}{Lemma\nobreakspace 11.1.13\null \nobreakspace\textup{{\textup  {(i)}}\null }}).
Its simplices are linear, and it is compatible with $\mathcal E$ (\lk{lemma.11.5.1}{Lemma\nobreakspace 11.5.1\null }).
The supremum defining $\dim A=a(A)+i+p$ is finite (\lk{definition.11.5.2}{Definition\nobreakspace 11.5.2\null }), so some $(\dim A)$-simplex $\tau$ of this refinement satisfies $\relint\tau\subseteq A$; pick $y\in\relint\tau$.
Because $y\in\overline{A'}$ and the refinement is locally finite, $y$ lies in the closure of an open simplex $\relint\sigma_0\subseteq A'$, so $\tau$ is a face of $\sigma_0$.
Write $\vec\tau\subseteq\vec\sigma_0$ for their direction spaces and $\pi$ for the linear part of $\pi_{\mathrm{base}}$.
Because $\pi(\tau)$ lies in the affine span of $\overline{X_i}\times P$, of dimension $i+p$, we have $\dim\ker(\pi|_{\vec\tau})\geq\dim\tau-(i+p)=a(A)$.
The affine map $(\last_{a(A')}x,\pi_{\mathrm{base}})$ is locally injective on the open subset $\relint\sigma_0$ of its affine span, so its linear part is injective on $\vec\sigma_0$.
Hence $\ker(\pi|_{\vec\sigma_0})$ injects into $\R^{a(A')}$ under $\last_{a(A')}$, giving $\dim\ker(\pi|_{\vec\sigma_0})\leq a(A')$.
Because $\ker(\pi|_{\vec\tau})\subseteq\ker(\pi|_{\vec\sigma_0})$, we obtain $a(A)\leq a(A')$.

\emph{Assertion~\lk{section*.1402}{\textup{{\textup  {(ii)}}\null }}.}
Because the pieces of $\mathcal E$ are unions of open simplices of a locally finite triangulation, they form a locally finite family in $U$.
Hence $\overline{\mathcal E^{\leq d}}=\bigcup_{a(A)\leq d}\overline{A}$.
Every piece $A''\in\mathcal E$ meeting $\overline A$ satisfies $A''\subseteq\overline A$ by the frontier condition, hence $a(A'')\leq a(A)\leq d$ by~\lk{section*.1401}{\textup{{\textup  {(i)}}\null }}.
Thus $\overline{\mathcal E^{\leq d}}\subseteq\mathcal E^{\leq d}$, so $\mathcal E^{\leq d}$ is closed in $U$.
\end{proof}

\begin{definition}[Naive coordinate-flag row germs]
\label{def:flfam-naive-row-germ}
Let $n,k\geq0$, let $P$ be a nonempty closed convex polyhedral set of dimension $p$, and let $X\in\{\DCone_k,\DCone_k^{\mathrm{cum}},\DSt{k}\}$ have rows $X_0,\ldots,X_k$.
A \emph{naive coordinate-flag row germ} of spatial dimension $n$ and directed degree $k$ over $X\times P$ is a triangulated partition $\mathcal E$ of an open subset $U\subseteq\R^n\times X\times P$ (\lk{definition.11.2.5}{Definition\nobreakspace 11.2.5\null }) such that:
\begin{enumerate}[label=\textup{(\arabic*)}]
  \item\ilb{item:flfam-naive-row-germ-rows} every piece $A\in\mathcal E$ lies in a single row $X_j\times P$;
  \item\ilb{item:flfam-naive-row-germ-charts} in \lk{notation.13.2.22}{Notation\nobreakspace 13.2.22\null }, for every $0\leq j\leq k$, every point of $U_j$ admits a row chart of $\mathcal E_j$ with base $S=X_j\times P$ (\lk{definition.13.2.16}{Definition\nobreakspace 13.2.16\null });
  \item\ilb{item:flfam-naive-row-germ-closed-ranks} for every integer $d$, the relative skeleton $\mathcal E^{\leq d}$ (\lk{notation.13.2.22}{Notation\nobreakspace 13.2.22\null }) is closed in $U$.
\end{enumerate}
\end{definition}

\begin{lemma}[Naive row germs restrict to rows and open sets and transport along row reduction]
\label{lem:flfam-naive-germ-basics}
Let $\mathcal E$ be a naive coordinate-flag row germ on an open $U\subseteq\R^n\times X\times P$ of directed degree $k$ (\lk{definition.13.4.11}{Definition\nobreakspace 13.4.11\null }).
\begin{enumerate}[label=\textup{(\roman*)}]
  \item\ilb{item:flfam-naive-germ-basics-rows} For every $0\leq j\leq k$, $(U_j,\mathcal E_j)$ belongs to $\PLStrat$.
  Every piece $A$ over $X_j\times P$ is a PL manifold with boundary of pure dimension $\dim A$, its relative spatial dimension $a(A)$ lies in $[0,n]$ and equals the spatial dimension of every row chart at a point of $A$, and $(\last_{a(A)}x,s,u)|_A$ is a local PL homeomorphism onto open subsets of $\R^{a(A)}\times X_j\times P$.
  Every piece of relative spatial dimension $n$ over $X_j\times P$ is open in $U_j$.
  \item\ilb{item:flfam-naive-germ-basics-restriction} For every open subset $W\subseteq U$, the restriction $\mathcal E|_W$ is a naive coordinate-flag row germ on $W$; every connected component $C$ of $A\cap W$ ($A\in\mathcal E$) satisfies $a(C)=a(A)$, so $(\mathcal E|_W)^{\leq d}=\mathcal E^{\leq d}\cap W$.
  \item\ilb{item:flfam-naive-germ-basics-row-reduction} Let $0\leq j\leq k$, let $s_0\in X_j$, and let $U_{\mathrm{row}}$, $P_{\mathrm{row}}$, and $\xi$ be row-reduction coordinates at $s_0$ (\lk{construction.13.4.6}{Construction\nobreakspace 13.4.6\null }).
  Transporting $\mathcal E|_{U\cap(\R^n\times U_{\mathrm{row}}\times P)}$ along $\id_{\R^n}\times\xi\times\id_P$ yields a naive coordinate-flag row germ of directed degree $k-j$ over $\DCone_{k-j}\times(P\times P_{\mathrm{row}})$ or $\DCone_{k-j}^{\mathrm{cum}}\times(P\times P_{\mathrm{row}})$ with unchanged relative spatial dimensions.
  If $X=\DCone_k^{\mathrm{cum}}$, transporting $\mathcal E$ along the linear identification $\DCone_k^{\mathrm{cum}}\cong\DCone_k$ of \lk{notation.13.2.21}{Notation\nobreakspace 13.2.21\null } yields a naive coordinate-flag row germ over $\DCone_k\times P$ with unchanged relative spatial dimensions.
\end{enumerate}
\end{lemma}
\begin{proof}[prf:flfam-naive-germ-basics]
\emph{Assertion~\lk{section*.1407}{\textup{{\textup  {(i)}}\null }}.}
By \lk{lemma.13.2.23}{Lemma\nobreakspace 13.2.23\null }, $(U_j,\mathcal E_j)$ is a triangulated partition over the connected PL manifold with boundary $S=X_j\times P$, with a row chart at every point by \lk{section*.1405}{Definition\nobreakspace 13.4.11\null \nobreakspace\textup{{\textup  {(2)}}\null }}.
Applying \lk{lemma.13.2.17}{Lemma\nobreakspace 13.2.17\null } and \lk{lemma.13.2.20}{Lemma\nobreakspace 13.2.20\null } with $S=X_j\times P$ gives all assertions except the last sentence, since row charts have spatial dimension in $[0,n]$ (\lk{definition.13.2.16}{Definition\nobreakspace 13.2.16\null }).
Let $A$ be a piece over $X_j\times P$ of relative spatial dimension $n$, and let $\varphi\colon V\times\Cone(L)\xrightarrow{\cong}W$ be a row chart at $e\in A$.
Both $V$ and $W$ are open subsets of $(n+j+p)$-manifolds with boundary, so they have dimension $n+j+p$.
If $L\neq\varnothing$, then $V\times\Cone(L)$ would have dimension $n+j+p+\dim L+1>n+j+p$ (\lk{definition.11.1.6}{Definition\nobreakspace 11.1.6\null }, \lk{definition.11.1.28}{Definition\nobreakspace 11.1.28\null }), a contradiction.
Hence $L=\varnothing$, $\Cone(L)=\{0\}$, and $W=\varphi(V\times\{0\})=A\cap W$, so $A$ is open in $U_j$.

\emph{Assertion~\lk{section*.1408}{\textup{{\textup  {(ii)}}\null }}.}
Let $(K,t)$ be a triangulation of $U$ compatible with $\mathcal E$.
By \lk{lemma.11.1.15}{Lemma\nobreakspace 11.1.15\null }, $W$ admits a compatible triangulation $(J,u)$ whose open simplices map affinely into open simplices of $(K,t)$, hence into single connected components of $A\cap W$ ($A\in\mathcal E$).
Thus $(W,\mathcal E|_W)$ is a triangulated partition whose pieces each lie in a single row.
Every component $C$ of $A\cap W$ is open in $A$, hence by~\lk{section*.1407}{\textup{{\textup  {(i)}}\null }} a PL manifold with boundary of the same pure dimension $\dim A$, so $a(C)=a(A)$ and the relative skeleta of $\mathcal E|_W$ are the relatively closed sets $\mathcal E^{\leq d}\cap W$.
Let $e\in C\subseteq A\cap W$ with $A$ over $X_j\times P$, and let $\varphi\colon V\times\Cone(L)\xrightarrow{\cong}W_1$ be a row chart of $\mathcal E_j$ at $e$ with $\varphi(v_0,0)=e$.
Because $L$ is compact, the open cones $\Cone_{<\varepsilon}(L)$ ($\varepsilon>0$) form a neighbourhood basis of $0$ in $\Cone(L)$.
Choose a connected relatively open neighbourhood $V'\subseteq V$ of $v_0$ and $\varepsilon>0$ with $W'=\varphi(V'\times\Cone_{<\varepsilon}(L))\subseteq W$.
Form $\operatorname{sh}_\varepsilon$ with a finite triangulation of $L$ compatible with its strata (\lk{lemma.11.5.3}{Lemma\nobreakspace 11.5.3\null }, \lk{lemma.11.1.12}{Lemma\nobreakspace 11.1.12\null }, \lk{lemma.11.2.16}{Lemma\nobreakspace 11.2.16\null }), and put $\varphi'=\varphi\circ(\id_{V'}\times\operatorname{sh}_\varepsilon)\colon V'\times\Cone(L)\xrightarrow{\cong}W'$ (\lk{section*.1283}{Lemma\nobreakspace 11.2.24\null \nobreakspace\textup{{\textup  {(i)}}\null }}).
By \lk{section*.1284}{Lemma\nobreakspace 11.2.24\null \nobreakspace\textup{{\textup  {(ii)}}\null }}, $\varphi'$ sends $V'\times\{0\}$ and $V'\times(0,\infty)L_c$ ($L_c$ a stratum of $L$) onto the connected sets $\varphi(V'\times\{0\})$ and $\varphi(V'\times(0,\varepsilon)L_c)$, which are the traces on $W'$ of the pieces of $\mathcal E_j|_{W_1}$.
For every piece $A'$ over $X_j\times P$, $A'\cap W_1$ is locally connected because $A'$ is a PL manifold with boundary, so its components are open in $A'\cap W_1$.
Their traces on $W'$ are disjoint, connected, and relatively open, and cover $A'\cap W'$, so they are the connected components of $A'\cap W'$.
Every connected subset of $A'\cap W'$ lies in one component of $A'\cap W$, so these are the pieces of $(\mathcal E|_W)_j|_{W'}$.
Moreover, $A\cap W'=\varphi(V'\times\{0\})$ is connected, contains $e$, and lies in $A\cap W$, so it equals $C\cap W'$.
Since $(\last_{a(A)},\pr_S)\circ\varphi'=\pr_{V'}$, the map $\varphi'$ is a row chart of $(\mathcal E|_W)_j$ at $e$.

\emph{Assertion~\lk{section*.1409}{\textup{{\textup  {(iii)}}\null }}.}
By \lk{lemma.13.4.7}{Lemma\nobreakspace 13.4.7\null }, $\xi$ is an affine homeomorphism of $U_{\mathrm{row}}$ onto an open subset $U'_{\mathrm{row}}$ of $P_{\mathrm{row}}\times\DCone_{k-j}$ (or $P_{\mathrm{row}}\times\DCone_{k-j}^{\mathrm{cum}}$) matching $U_{\mathrm{row}}\cap X_h$ with row $h-j$ ($j\leq h\leq k$).
Reordering coordinates, $\Xi=\id_{\R^n}\times\xi\times\id_P$ is an affine homeomorphism of $\R^n\times U_{\mathrm{row}}\times P$ onto an open subset of $\R^n\times\DCone_{k-j}\times(P\times P_{\mathrm{row}})$ (or $\R^n\times\DCone_{k-j}^{\mathrm{cum}}\times(P\times P_{\mathrm{row}})$).
By~\lk{section*.1408}{\textup{{\textup  {(ii)}}\null }}, $\mathcal E|_{U\cap(\R^n\times U_{\mathrm{row}}\times P)}$ is a naive coordinate-flag row germ.
Transporting a compatible triangulation along the affine homeomorphism $\Xi$ shows that the pushforward $\Xi_*(\mathcal E|_{U\cap(\R^n\times U_{\mathrm{row}}\times P)})$ is a triangulated partition (\lk{definition.11.1.6}{Definition\nobreakspace 11.1.6\null }, \lk{definition.11.2.5}{Definition\nobreakspace 11.2.5\null }) whose pieces are connected and lie in single rows.
Every piece $A$ over row $h$ goes to row $h-j$ with unchanged dimension, and $\dim A-h-p=\dim A-(h-j)-(p+j)$, so relative spatial dimensions are unchanged and relative skeleta remain closed.
Every row chart $\varphi$ of spatial dimension $a$ at a point of row $h$ transports to the row chart $\Xi\circ\varphi\circ(\Xi_a^{-1}\times\id)$ with $\Xi_a=\id_{\R^a}\times\xi\times\id_P$, because $\xi$ maps $U_{\mathrm{row}}\cap X_h$ homeomorphically onto an open subset of row $h-j$ and depends only on the base coordinate.
Moreover, $P\times P_{\mathrm{row}}$ is a nonempty closed convex polyhedral set.
When $X=\DCone_k^{\mathrm{cum}}$, let $\lambda\colon\DCone_k^{\mathrm{cum}}\xrightarrow{\cong}\DCone_k$ be the row-preserving linear identification of \lk{notation.13.2.21}{Notation\nobreakspace 13.2.21\null }; transporting triangulations and row charts along $\Xi=\id_{\R^n}\times\lambda\times\id_P$ with base factor $\Xi_a=\id_{\R^a}\times\lambda\times\id_P$ yields a naive coordinate-flag row germ over $\DCone_k\times P$ with unchanged relative spatial dimensions.
\end{proof}

\begin{lemma}[A naive row germ is a coordinate-flag row germ exactly when it is conically-PL]
\label{lem:flfam-naive-germ-comparison}
Let $n,k\geq0$, let $P$ be a parameter polytope, let $X\in\{\DCone_k,\DCone_k^{\mathrm{cum}},\DSt{k}\}$, and let $U\subseteq\R^n\times X\times P$ be open.
A partition $\mathcal E$ of $U$ is a coordinate-flag row germ (\lk{definition.13.4.5}{Definition\nobreakspace 13.4.5\null }) if and only if it is a naive coordinate-flag row germ (\lk{definition.13.4.11}{Definition\nobreakspace 13.4.11\null }) and $(U,\mathcal E)\in\PLStrat$.
\end{lemma}
\begin{proof}[prf:flfam-naive-germ-comparison]
If $\mathcal E$ is a naive coordinate-flag row germ with $(U,\mathcal E)\in\PLStrat$, then by \lk{lemma.11.2.42}{Lemma\nobreakspace 11.2.42\null } the strata of $\mathcal E|_{U_j}$ are $\mathcal E_j$, so \lk{section*.1405}{Definition\nobreakspace 13.4.11\null \nobreakspace\textup{{\textup  {(2)}}\null }} provides the charts required by \lk{section*.1392}{Definition\nobreakspace 13.4.5\null \nobreakspace\textup{{\textup  {(i)}}\null }}.
Conversely, every coordinate-flag row germ is a triangulated partition (\lk{lemma.11.5.3}{Lemma\nobreakspace 11.5.3\null }) satisfying \lk{section*.1404}{Definition\nobreakspace 13.4.11\null \nobreakspace\textup{{\textup  {(1)}}\null }} and \lk{section*.1405}{Definition\nobreakspace 13.4.11\null \nobreakspace\textup{{\textup  {(2)}}\null }}, and its relative skeleta $\mathcal E^{\leq d}$ are closed in $U$ by \lk{section*.1402}{Lemma\nobreakspace 13.4.10\null \nobreakspace\textup{{\textup  {(ii)}}\null }}: conicality gives the frontier condition (\lk{proposition.11.2.31}{Proposition\nobreakspace 11.2.31\null }), and the row charts make every $(\last_{a(A)}x,\pi_{\mathrm{base}})|_A$ locally injective with $a(A)\in[0,n]$ (\lk{lemma.13.2.17}{Lemma\nobreakspace 13.2.17\null } on each row).
\end{proof}

\begin{lemma}[Connectedness of a level with one exceptional point]
\label{lem:flfam-exceptional-level}
Let $E$ be a nonempty connected compact polyhedron, let $q\colon E\to[-1,1]$ be PL, and let $o\in q^{-1}(0)$.
If every $e\in E\setminus\{o\}$ lies in the image of a chart of $q$ (\lk{definition.12.1.1}{Definition\nobreakspace 12.1.1\null }), then $q^{-1}(0)$ is connected.
\end{lemma}
\begin{proof}[prf:flfam-exceptional-level]
Suppose a nonempty connected component $C$ of $q^{-1}(0)$ satisfies $o\notin C$.
By \lk{lemma.11.1.24}{Lemma\nobreakspace 11.1.24\null }, $q^{-1}(0)$ is a closed compact subpolyhedron of $E$, so by \lk{lemma.11.1.12}{Lemma\nobreakspace 11.1.12\null } it has finitely many connected components, each closed in $E$.
Hence $O=E\setminus(q^{-1}(0)\setminus C)$ is an open neighbourhood of $C$ in $E\setminus\{o\}$ with $O\cap q^{-1}(0)=C$, covered by images of charts of $q$.
Applying \lk{proposition.A.11.6}{Proposition\nobreakspace A.11.6\null } to a finite triangulation of $E$ and the open cover $\{O,E\setminus C\}$ yields a finite subdivision of $E$ whose closed vertex stars meeting $C$ lie in $O$; taking $N$ to be the union of these closed stars gives a compact polyhedral neighbourhood $N\subseteq O$ with $C\subseteq\operatorname{int}_E(N)$.
Because $\partial_E N=N\setminus\operatorname{int}_E(N)$ is compact and $\partial_E N\cap q^{-1}(0)=\varnothing$, choose $0<2\varepsilon<1$ with $[-2\varepsilon,2\varepsilon]\cap q(\partial_E N)=\varnothing$.
Then $M=N\cap q^{-1}([-2\varepsilon,2\varepsilon])\subseteq\operatorname{int}_E(N)$ is compact with $M\cap q^{-1}(0)=C$ and $q|_M\colon M\to[-2\varepsilon,2\varepsilon]$ has local products (\lk{definition.12.1.1}{Definition\nobreakspace 12.1.1\null }).
By \lk{proposition.12.1.10}{Proposition\nobreakspace 12.1.10\null }, there is a PL homeomorphism $h\colon C\times[-2\varepsilon,2\varepsilon]\xrightarrow{\cong}M$ over $[-2\varepsilon,2\varepsilon]$ with $h(-,0)=\id_C$.
Its image $h(C\times(-2\varepsilon,2\varepsilon))=\operatorname{int}_E(N)\cap q^{-1}((-2\varepsilon,2\varepsilon))$ is clopen in $q^{-1}((-2\varepsilon,2\varepsilon))$, so $C_\pm=h(C\times\{\pm\varepsilon\})$ is a connected component of $q^{-1}(\pm\varepsilon)$.
Applying \lk{proposition.12.1.10}{Proposition\nobreakspace 12.1.10\null } on $[\varepsilon,1]$ and $[-1,-\varepsilon]$ yields normalized PL products $G_+\colon q^{-1}(\varepsilon)\times[\varepsilon,1]\xrightarrow{\cong}q^{-1}([\varepsilon,1])$ and $G_-\colon q^{-1}(-\varepsilon)\times[-1,-\varepsilon]\xrightarrow{\cong}q^{-1}([-1,-\varepsilon])$.
On $q^{-1}([\varepsilon,2\varepsilon))$, both $G_+(C_+\times[\varepsilon,2\varepsilon))$ and $h(C\times[\varepsilon,2\varepsilon))$ are the connected component containing $C_+$, so they coincide; applying the same identification under $t\mapsto-t$ gives $G_-(C_-\times(-2\varepsilon,-\varepsilon])=h(C\times(-2\varepsilon,-\varepsilon])$.
Hence $W=h(C\times[-\varepsilon,\varepsilon])\cup G_+(C_+\times[\varepsilon,1])\cup G_-(C_-\times[-1,-\varepsilon])$ is nonempty, open and compact, hence closed, in $E$, and $o\notin W$, contradicting connectedness of $E$.
\end{proof}

\begin{lemma}[Finite trailing fibres]
\label{lem:flfam-tail-fibres-avoidance}
Let $K$ be a compact polyhedron, let $\mathcal K$ be a partition of $K$ admitting a compatible triangulation (\lk{definition.11.2.1}{Definition\nobreakspace 11.2.1\null }), let $\pi\colon K\to\R^n$ be PL, and let $a\colon\mathcal K\to\{0,\ldots,n\}$ be such that $\last_{a(Q)}\circ\pi$ is locally injective on $Q$ for every $Q\in\mathcal K$.
Let $0\leq d\leq n$.
If $Z\subseteq K$ is closed and $Z\subseteq\bigcup\{Q\in\mathcal K:a(Q)\leq d\}$, then $(\last_d\circ\pi)|_Z$ has finite fibres.
\end{lemma}
\begin{proof}[prf:flfam-tail-fibres-avoidance]
Refine a triangulation of $K$ compatible with $\mathcal K$ so that $\pi$ maps every simplex affinely into a simplex of a fixed geometric triangulation of $\R^n$ (\lk{lemma.11.1.14}{Lemma\nobreakspace 11.1.14\null }).
This refinement is finite (\lk{lemma.11.1.12}{Lemma\nobreakspace 11.1.12\null }), and each of its open simplices lies in a single piece $Q\in\mathcal K$.
If $\relint(\sigma)$ meets $Z$, its containing piece $Q\in\mathcal K$ satisfies $a(Q)\leq d$, so $\last_d\circ\pi$ is locally injective on $\relint(\sigma)$.
Since the map is affine on $\sigma$, it is injective there.
These finitely many simplices cover $Z$, so each fibre on $Z$ is finite.
\end{proof}

\begin{lemma}[Box sides avoiding closed sets]
\label{lem:flfam-box-avoidance}
Let $K$ be compact, let $\pi=(\pi_1,\ldots,\pi_n)\colon K\to\R^n$ be continuous, fix $v\in\R^n$ and $\lambda_i^-,\lambda_i^+>0$ ($1\leq i\leq n$), and write $I_i(h)=[v_i-\lambda_i^-h,v_i+\lambda_i^+h]$ for $h>0$.
Let $K_1,\ldots,K_n\subseteq K$ be closed subsets such that, for each $1\leq i\leq n$, the set
\[
  \Sigma_i=\bigl\{\pi_i(x):x\in K_i,\ \pi_j(x)=v_j\text{ for all }j>i\bigr\}
\]
is finite, and let $J\subseteq\{1,\ldots,n\}$ be a set of indices with $\Sigma_i\subseteq\{v_i\}$ for every $i\in J$.
Then for every $\varepsilon>0$ there exist $\varepsilon>\delta_1>\cdots>\delta_n>0$ such that, for every $1\leq i\leq n$, no point $x\in K_i$ with $\pi_j(x)\in I_j(\delta_j)$ for all $j>i$ satisfies $\pi_i(x)\in\partial I_i(\delta_i)$, nor, when $i\in J$, $\pi_i(x)\notin\operatorname{int}I_i(\delta_i)$.
\end{lemma}
\begin{proof}[prf:flfam-box-avoidance]
For $n=0$ there is nothing to choose; assume $n\geq1$.
Choose $\delta_1,\ldots,\delta_n$ in increasing order of the index.
At step $i$, pick $\delta_i\in(0,\varepsilon)$ below $\delta_{i-1}$ (if $i>1$) and all bounds imposed so far, with both endpoints of $I_i(\delta_i)$ outside the finite set $\Sigma_i$.
Let $M_i\subseteq K_i$ be the compact set of points $x$ with $\pi_i(x)\in\partial I_i(\delta_i)$ if $i\notin J$, and with $\pi_i(x)\notin\operatorname{int}I_i(\delta_i)$ if $i\in J$.
Then $M_i$ misses $\{\pi_{>i}=v_{>i}\}$: if $i\notin J$, because the endpoints of $I_i(\delta_i)$ avoid $\Sigma_i$; if $i\in J$, because $\Sigma_i\subseteq\{v_i\}\subseteq\operatorname{int}I_i(\delta_i)$.
In particular $M_n=\varnothing$.
For $i<n$ with $M_i\neq\varnothing$, the continuous function $x\mapsto\max_{j>i}\abs{\pi_j(x)-v_j}$ therefore has a positive minimum $\eta_i$ on $M_i$; impose the bound $\max\{\lambda_j^-,\lambda_j^+\}\,\delta_j<\eta_i$ for every $j>i$.
A point of $M_i$ with $\pi_j\in I_j(\delta_j)$, hence $\abs{\pi_j-v_j}<\eta_i$, for all $j>i$ would contradict the choice of $\eta_i$.
\end{proof}

\begin{lemma}[A connected skeleton meets the tail fibre through $o$ only in $o$]
\label{lem:flfam-connected-skeleton-tails}
Fix $o\in(-1,1)^n$, and let $\{o\}=Z_0\subseteq Z_1\subseteq\cdots\subseteq Z_n=[-1,1]^n$ be connected compact subpolyhedra.
Assume that every $x\in[-1,1]^n$ has an open neighbourhood $U\subseteq\R^n$ and some $\mathcal U\in\PLStrat$ on $U$ with the following properties:
\begin{enumerate}[label=\textup{(\roman*)}]
  \item\ilb{item:flfam-connected-skeleton-tails-agreement-extended-skeletal-filtration} for every $0\leq d\leq n$, the union of the strata of $\mathcal U$ of dimension at most $d$ meets $[-1,1]^n\cap U$ in $Z_d\cap U$;
  \item\ilb{item:flfam-connected-skeleton-tails-row-charts-boundary-tail-dimension-bounds} $\mathcal U$ has a row chart at $x$ of some spatial dimension $a$ (\lk{definition.13.2.16}{Definition\nobreakspace 13.2.16\null }, with $S=\{\bullet\}$), and $a\geq n-i+1$ for every $i$ with $x_i=\pm1$.
\end{enumerate}
Then
\[
  Z_d\cap\bigl\{x\in[-1,1]^n:\last_d x=\last_d o\bigr\}=\{o\}
  \qquad(0\leq d\leq n).
\]
\end{lemma}
\begin{proof}[prf:flfam-connected-skeleton-tails]
We prove the display by induction on $d\in\{0,\ldots,n\}$; the cases $d=0$ and $d=n$ are immediate.
Fix $1\leq d<n$, assume the display holds for all $0\leq j<d$, and set
\[
  X_j=Z_d\cap\bigl\{x\in[-1,1]^n:\last_j x=\last_j o\bigr\}
  \qquad(0\leq j\leq d).
\]

\emph{Step~1: $X_j$ is connected for every $0\leq j\leq d$.}
We induct on $j$; the base case $X_0=Z_d$ is connected by hypothesis.
Suppose $0\leq j<d$ and $X_j$ is connected.
Set $m=n-j$, let $\kappa\colon[-1,1]\xrightarrow{\cong}[-1,1]$ be affine on $[-1,o_m]$ and $[o_m,1]$ with $\kappa(o_m)=0$ and $\kappa(\pm1)=\pm1$, and put $f=\kappa\circ x_m\colon X_j\to[-1,1]$, so $f^{-1}(0)=X_{j+1}$.
Let $x\in X_j\setminus\{o\}$.
By the display for $j<d$ (outer induction hypothesis), $x\notin Z_j$, so the row chart at $x$ has spatial dimension $a\geq j+1$, and $a\geq n-i+1$ for every $i$ with $x_i=\pm1$; every such $i$ satisfies $i\leq m$, since $x_{>m}=o_{>m}\in(-1,1)^j$.
Hence $x_m$, $\last_j x$, and every $x_i$ with $\abs{x_i}=1$ are coordinates of $\last_a x$, the spatial base coordinates of the row chart.
Shrink the chart to a product of open intervals in the base coordinates and a truncated open cone, so that its image misses $o$ and every inequality $\abs{x_i}<1$ valid at $x$ holds on it.
Keep the cone pieces $T$ with $a+\dim T\leq d$, impose $\last_j x=\last_j o$, and clip every coordinate with $\abs{x_i}=1$ to $[-1,1]$.
With $\kappa(x_m)$ as base coordinate, this is a chart of $f|_{X_j\setminus\{o\}}$ at $x$ (\lk{definition.12.1.1}{Definition\nobreakspace 12.1.1\null }).
Hence \lk{lemma.13.4.14}{Lemma\nobreakspace 13.4.14\null } makes $X_{j+1}$ connected.

\emph{Step~2: $X_d\cap\partial[-1,1]^n=\varnothing$.}
If $x\in X_d$ satisfied $\abs{x_i}=1$ for some $i$, then $i\leq n-d$ (because $o\in(-1,1)^n$ and $\last_d x=\last_d o$), whence $a\geq n-i+1\geq d+1$, contradicting $x\in Z_d$.

\emph{Step~3: $X_d=\{o\}$.}
By Step~1, $X_d$ is connected and contains $o$.
By Step~2 and the outer induction hypothesis for $d-1$, every $x\in X_d\setminus\{o\}$ lies in $(-1,1)^n\setminus Z_{d-1}$, hence in a $d$-stratum open in $Z_d$ near $x$ where $\last_d x$ is locally injective, making $x$ isolated in $X_d$ and contradicting connectedness.
\end{proof}

\begin{lemma}[Uniform avoidance on clipped box sides]
\label{lem:rgeo-small-transverse-boxes}
Let $n\geq1$ and let $\mathcal E$ be a coordinate-flag row germ (\lk{definition.13.4.5}{Definition\nobreakspace 13.4.5\null }) on an open subset of $\R^n\times X\times P$ containing $Q\times\{b_0\}$ for a compact coordinate box $Q$, where $b_0\in X\times P$. Fix $v\in\operatorname{int}(Q)$, and for each $1\leq i\leq n$ fix $\lambda_i^-,\lambda_i^+>0$ and write $I_i(h)=[v_i-\lambda_i^-h,v_i+\lambda_i^+h]$. Set
\[
  S_i=\{x\in Q:(x,b_0)\in\mathcal E^{\leq n-i}\}.
\]
Choose a subset $J\subseteq\{1,\ldots,n\}$ such that $S_i\cap\{x_{>i}=v_{>i}\}\subseteq\{x_i=v_i\}$ for each $i\in J$.
For every $\varepsilon>0$ there exist widths $\varepsilon>a_1>\cdots>a_n>0$ and a neighbourhood $V$ of $b_0$ such that $Q\times V$ lies in the domain and $\prod_i I_i(a_i)\subseteq\operatorname{int}(Q)$. For every $b\in V$ and $x\in Q$ with $x_j\in I_j(a_j)$ for all $j>i$, we have $(x,b)\notin\mathcal E^{\leq n-i}$ whenever $x_i\in\partial I_i(a_i)$. For $i\in J$, the same holds whenever $x_i\notin\operatorname{int} I_i(a_i)$.
\end{lemma}
\begin{proof}[prf:rgeo-small-transverse-boxes]
The skeleta of $\mathcal E$ are closed (\lk{lemma.13.4.13}{Lemma\nobreakspace 13.4.13\null }, \lk{section*.1406}{Definition\nobreakspace 13.4.11\null \nobreakspace\textup{{\textup  {(3)}}\null }}). Take a finite triangulation of $Q$ compatible with the stratum intersections at $b_0$ by cutting a compatible ambient triangulation along the compact subpolyhedron $Q\times\{b_0\}$ (\lk{lemma.11.1.24}{Lemma\nobreakspace 11.1.24\null }, \lk{section*.1240}{Lemma\nobreakspace 11.1.13\null \nobreakspace\textup{{\textup  {(i)}}\null }}). Substituting $b_0$ into the row chart at a point of relative spatial dimension $a$ makes $\last_a$ locally injective on the stratum intersection at $b_0$ (\lk{lemma.11.2.45}{Lemma\nobreakspace 11.2.45\null }, \lk{lemma.13.2.17}{Lemma\nobreakspace 13.2.17\null }). By \lk{lemma.13.4.15}{Lemma\nobreakspace 13.4.15\null }, each set $S_i\cap\{x_{>i}=v_{>i}\}$ is finite.

Choose $\varepsilon'\in(0,\varepsilon]$ such that $I_i(\varepsilon')$ lies inside the $i$th factor of $\operatorname{int}(Q)$ for every $i$.
Apply \lk{lemma.13.4.16}{Lemma\nobreakspace 13.4.16\null } to the compact set $Q$ with the coordinate projections, the point $v$, the slopes $\lambda_i^\pm$, the closed sets $K_i=S_i$, whose sets $\Sigma_i$ are the finite sets of $x_i$ with $x\in S_i\cap\{x_{>i}=v_{>i}\}$, the given $J$ (for which $\Sigma_i\subseteq\{v_i\}$ by the choice of $J$), and $\varepsilon'$.
The resulting widths $\varepsilon>a_1>\cdots>a_n>0$ satisfy $\prod_iI_i(a_i)\subseteq\operatorname{int}(Q)$.

For each $i$, let $C_i\subseteq Q$ be the compact sector cut out by $x_j\in I_j(a_j)$ for all $j>i$ and by $x_i\in\partial I_i(a_i)$ if $i\notin J$, or $x_i\notin\operatorname{int}I_i(a_i)$ if $i\in J$. The choice of widths gives $C_i\cap S_i=\varnothing$. Choose a compact neighbourhood $V_0$ of $b_0$ such that $Q\times V_0$ lies in the domain. The projection to $V_0$ of $(C_i\times V_0)\cap\mathcal E^{\leq n-i}$ is compact and misses $b_0$. A neighbourhood $V$ in $V_0$ missing these finitely many projections has the asserted uniform avoidance.
\end{proof}

\begin{proposition}[Small boxes meet each tail fibre of a skeleton only at the centre]
\label{prop:flfam-uniform-tail-box}
Let $\mathcal E$ be a coordinate-flag row germ of directed degree $0$ on an open subset $U\subseteq\R^n\times P$ (\lk{definition.13.4.5}{Definition\nobreakspace 13.4.5\null }), and let $u_0\in P$ be such that $(0,u_0)$ lies in a stratum of $\mathcal E$ of the form $\{0\}\times V_0$ with $V_0\subseteq P$ relatively open.
Then for every $\varepsilon>0$ there exist $0<\delta_1,\ldots,\delta_n<\varepsilon$ and a compact convex polyhedral neighbourhood $K\subseteq P$ of $u_0$ of diameter less than $\varepsilon$ such that $D_\delta\times K\subseteq U$, where $D_\delta=\prod_{i=1}^n[-\delta_i,\delta_i]$, and for every $u\in K$ and every $0\leq d\leq n$,
\[
  \bigl\{x\in D_\delta:(x,u)\in\mathcal E^{\leq d},\ \last_d x=0\bigr\}=\{0\}
\]
(\lk{notation.13.2.14}{Notation\nobreakspace 13.2.14\null }).
\end{proposition}
\begin{proof}[prf:flfam-uniform-tail-box]
If $n=0$, take $D_\delta=\{0\}$ and choose $K$ to be a compact convex polyhedral neighbourhood of $u_0$ in $V_0$ of diameter less than $\varepsilon$.
Assume $n\geq1$.

\emph{Step~1: the box faces avoid the skeleta uniformly over $K$.}
Slicing the row charts of $\mathcal E$ at $u=u_0$ gives $\mathcal E_{u_0}\in\PLStrat$ (\lk{lemma.11.3.11}{Lemma\nobreakspace 11.3.11\null }) with $0$ a $0$-stratum.
Take a common refinement of a triangulation of $\mathcal E_{u_0}$ compatible with its strata and a geometric triangulation in the Euclidean coordinates of $\R^n$ (\lk{lemma.11.1.15}{Lemma\nobreakspace 11.1.15\null }, \lk{section*.1240}{Lemma\nobreakspace 11.1.13\null \nobreakspace\textup{{\textup  {(i)}}\null }}), refine the compact closed star of the carrier simplex of $0$ so that $0$ is a vertex (\lk{lemma.11.1.5}{Lemma\nobreakspace 11.1.5\null }, \lk{proposition.A.11.8}{Proposition\nobreakspace A.11.8\null }), and extend to a compatible geometric triangulation of $\mathcal E_{u_0}$ (\lk{proposition.A.11.13}{Proposition\nobreakspace A.11.13\null }). Choose a closed box $C$ centred at $0$ inside $\ost(0)$ with $C\times\{u_0\}\subseteq U$.
Apply \lk{lemma.13.4.18}{Lemma\nobreakspace 13.4.18\null } to $Q=C$, $b_0=u_0$, $v=0$, $\lambda_i^-=\lambda_i^+=1$, and $J=\varnothing$. Take $K\subseteq V\cap V_0$ to be a compact convex polyhedral neighbourhood of $u_0$ of diameter less than $\varepsilon$, and denote the resulting box by $D_\delta$. Each face $F_i^\pm=D_\delta\cap\{x_i=\pm\delta_i\}$ lies in the clipped side in coordinate $i$, so $(F_i^\pm\times K)\cap\mathcal E^{\leq n-i}=\varnothing$.

\emph{Step~2: each fibre skeleton is connected.}
Because $D_\delta$ is centred at $0$ inside $\ost(0)$, each $\mathcal E^{\leq d}\cap(D_\delta\times\{u_0\})$ contracts radially to $0$, and $\mathcal E^{\leq0}\cap(D_\delta\times\{u_0\})=\{0\}$.
Let $(x,u)\in D_\delta\times K$, and let $a$ be its relative spatial dimension.
For every $i$ with $x_i=\pm\delta_i$, we have $x\in F_i^\pm$, so $(x,u)\notin\mathcal E^{\leq n-i}$ by Step~1, giving $a\geq n-i+1$.
Hence $x_i$ is a coordinate of $\last_a x$ in a row chart at $(x,u)$ (\lk{definition.13.4.5}{Definition\nobreakspace 13.4.5\null }).
Shrink the chart to a product of open intervals in the coordinates $\last_a x$, a relatively open parameter set $J$, and a truncated open cone, so that every inequality $\abs{x_i}<\delta_i$ valid at $(x,u)$ holds on it.
Clip every coordinate with $\abs{x_i}=\delta_i$ to $[-\delta_i,\delta_i]$, and $J$ to $J\cap K$.
The intervals determine membership in the faces $F_i^\pm\times K$, and the cone pieces determine membership in the skeleta $\mathcal E^{\leq d}$.
Hence $\pr_K\colon D_\delta\times K\to K$ has local products preserving these faces and skeleta (\lk{definition.12.1.1}{Definition\nobreakspace 12.1.1\null }).
Applying \lk{theorem.12.1.12}{Theorem\nobreakspace 12.1.12\null } with \lk{lemma.12.1.5}{Lemma\nobreakspace 12.1.5\null } at $u_0$ shows that for every $u\in K$ and every $0\leq d\leq n$, $\mathcal E^{\leq d}\cap(D_\delta\times\{u\})$ is connected, and $\mathcal E^{\leq0}\cap(D_\delta\times\{u\})=\{0\}$.

\emph{Step~3: each tail fibre through $0$ is $\{0\}$.}
Rescaling $D_\delta\cong[-1,1]^n$ and applying \lk{lemma.13.4.17}{Lemma\nobreakspace 13.4.17\null } at $o=0$ to each fibre $\mathcal E_u$ ($u\in K$) gives $\{x\in D_\delta:(x,u)\in\mathcal E^{\leq d},\ \last_d x=0\}=\{0\}$.
\end{proof}

\begin{construction}[Shifted germ and tangent fan at a zero-row piece]
\label{con:flfam-tangent-fan}
Let $n\geq1$, $k\geq0$, and let $P$ be a parameter polytope of dimension $p$.
Let $\mathcal E$ be a naive coordinate-flag row germ on an open subset $U\subseteq\R^n\times\DCone_k\times P$ (\lk{definition.13.4.11}{Definition\nobreakspace 13.4.11\null }), and let $e_0=(x_0,0,u_0)\in U$ lie in a zero-row piece $A_0$ of relative spatial dimension $a\in\{0,\ldots,n-1\}$.
Put $c=n-a\geq1$, $z_0=\last_a x_0$, and
\[
  N=\R^c\times\DCone_k,
  \qquad
  Q=\R^a\times T_{u_0}P,
  \qquad
  T_{u_0}P=\R_{\geq0}(P-u_0),
\]
writing $x=(x_{\leq c},z)$ with $z=\last_a x$.
\begin{enumerate}[label=\textup{(\arabic*)}]
  \item\ilb{item:flfam-tangent-fan-graph} Choose a row chart $\varphi\colon V'\times\Cone(L)\xrightarrow{\cong}W_0$ of $\mathcal E_0$ at $e_0$ (\lk{section*.1405}{Definition\nobreakspace 13.4.11\null \nobreakspace\textup{{\textup  {(2)}}\null }}), and define the PL map $\Gamma\colon V'\to\R^c$ by $\Gamma(z,u)=\pr_{\R^c}\varphi(z,u,0)$.
  \item\ilb{item:flfam-tangent-fan-neighbourhoods} Choose an open neighbourhood $W'\subseteq U\setminus\mathcal E^{\leq a-1}$ of $e_0$ with $W'\cap(\R^n\times\{0\}\times P)\subseteq W_0$ and $(\last_a,\pr_P)(W')\subseteq V'$ (\lk{section*.1406}{Definition\nobreakspace 13.4.11\null \nobreakspace\textup{{\textup  {(3)}}\null }}).
  Choose a connected relatively open convex neighbourhood $V_\Gamma\subseteq V'$ of $(z_0,u_0)$ with $(\Gamma(z,u),z,0,u)\in W'$ for every $(z,u)\in V_\Gamma$, and put $W_\Gamma=W'\cap(\last_a,\pr_P)^{-1}(V_\Gamma)$.
  \item\ilb{item:flfam-tangent-fan-shift} Put $\Theta(x_{\leq c},z,\beta,u)=(x_{\leq c}-\Gamma(z,u),z,\beta,u)$ on $W_\Gamma$, the \emph{shifted germ} $\widetilde{\mathcal E}=\Theta_*(\mathcal E|_{W_\Gamma})$ (\lk{definition.13.2.9}{Definition\nobreakspace 13.2.9\null }), and $p_*=\Theta(e_0)=(0,z_0,0,u_0)$.
  \item\ilb{item:flfam-tangent-fan-tangent-fan} Take a common refinement of a triangulation of $\Theta(W_\Gamma)$ compatible with $\widetilde{\mathcal E}$ and a geometric triangulation in the Euclidean coordinates of $\R^n\times\DCone_k\times P$ (\lk{lemma.11.1.15}{Lemma\nobreakspace 11.1.15\null }, \lk{section*.1240}{Lemma\nobreakspace 11.1.13\null \nobreakspace\textup{{\textup  {(i)}}\null }}), refine the compact closed star of the carrier simplex of $p_*$ so that $p_*$ is a vertex (\lk{lemma.11.1.5}{Lemma\nobreakspace 11.1.5\null }, \lk{proposition.A.11.8}{Proposition\nobreakspace A.11.8\null }), and extend to a compatible geometric triangulation of $\widetilde{\mathcal E}$ (\lk{proposition.A.11.13}{Proposition\nobreakspace A.11.13\null }), with open star $\ost(p_*)$.
  Identify $(\tilde x_{\leq c},z,\beta,u)-p_*$ with $((\tilde x,\beta),(\tilde z,\tilde u))\in N\times Q$, where $\tilde x=\tilde x_{\leq c}$, $\tilde z=z-z_0$, and $\tilde u=u-u_0$.
  In these coordinates, write $\mathcal F_{\mathrm{tan}}$ for the tangent fan at $p_*$ of the finite closed star of $p_*$ (\lk{definition.11.3.4}{Definition\nobreakspace 11.3.4\null }), which consists of the cones $\R_{\geq0}(\kappa-p_*)$ over the simplices $\kappa$ with vertex $p_*$.
  \item\ilb{item:flfam-tangent-fan-radial-extension} The \emph{tangent partition} $\mathcal E_{\mathrm{tan}}$ is the collection of cones $\R_{>0}(T-p_*)=\{\lambda(y-p_*):\lambda>0,\ y\in T\}$ over the pieces $T$ of $\widetilde{\mathcal E}|_{\ost(p_*)}$.
\end{enumerate}
Rows, relative spatial dimensions, skeleta, and row charts of $\mathcal E_{\mathrm{tan}}$ are read through the linear isomorphism
\[
  N\times Q=\R^c\times\DCone_k\times\R^a\times T_{u_0}P\xrightarrow{\;\cong\;}\R^n\times\DCone_k\times T_{u_0}P,
  \qquad
  (\tilde x,\beta,\tilde z,\tilde u)\longmapsto\bigl((\tilde x,\tilde z),\beta,\tilde u\bigr),
\]
under which the spatial coordinate is $(\tilde x,\tilde z)\in\R^n$ and, for every integer $a\leq b\leq n$, $\last_b(\tilde x,\tilde z)=(\last_{b-a}\tilde x,\tilde z)$.
\end{construction}

\begin{lemma}[The zero-row piece is a graph and the shifted germ is a naive row germ]
\label{lem:flfam-shifted-germ}
Let $\mathcal E$, $e_0$, $A_0$, $a$, $c$, $\Gamma$, $V_\Gamma$, $W_\Gamma$, $\Theta$, $\widetilde{\mathcal E}$, and $p_*$ be as in \lk{construction.13.4.20}{Construction\nobreakspace 13.4.20\null }.
Then:
\begin{enumerate}[label=\textup{(\roman*)}]
  \item\ilb{item:flfam-across-row-carrier-central-graph-continued-germ} $A_0\cap W_\Gamma=\{(\Gamma(z,u),z,0,u):(z,u)\in V_\Gamma\}$, every piece meeting $W_\Gamma$ has relative spatial dimension at least $a$, and every zero-row point of $W_\Gamma\setminus A_0$ lies in a piece of relative spatial dimension strictly greater than $a$;
  \item\ilb{item:flfam-shifted-germ-naive} $\widetilde{\mathcal E}$ is a naive coordinate-flag row germ on $\Theta(W_\Gamma)$ over $\DCone_k\times P$ with unchanged relative spatial dimensions and
  \[
    \Theta(A_0\cap W_\Gamma)=\{(0,z,0,u):(z,u)\in V_\Gamma\};
  \]
  if moreover $\mathcal E$ is a coordinate-flag row germ (\lk{definition.13.4.5}{Definition\nobreakspace 13.4.5\null }), then so is $\widetilde{\mathcal E}$.
\end{enumerate}
\end{lemma}
\begin{proof}[prf:flfam-shifted-germ]
\emph{Assertion~\lk{section*.1425}{\textup{{\textup  {(i)}}\null }}.}
The row chart $\varphi\colon V'\times\Cone(L)\xrightarrow{\cong}W_0$ at $e_0$ represents $A_0\cap W_0$ as the graph $\{(\Gamma(z,u),z,0,u):(z,u)\in V'\}$ (\lk{definition.13.2.16}{Definition\nobreakspace 13.2.16\null }).
By \lk{section*.1421}{Construction\nobreakspace 13.4.20\null \nobreakspace\textup{{\textup  {(2)}}\null }}, the zero row of $W_\Gamma$ lies in $W_0$, $(\last_a,\pr_P)(W_\Gamma)\subseteq V_\Gamma$, and $W_\Gamma$ contains the part of this graph over $V_\Gamma$.
Hence $A_0\cap W_\Gamma=\{(\Gamma(z,u),z,0,u):(z,u)\in V_\Gamma\}$.
Since $W_\Gamma\cap\mathcal E^{\leq a-1}=\varnothing$, every piece meeting $W_\Gamma$ has relative spatial dimension at least $a$.
Every zero-row point $e\in W_\Gamma\setminus A_0$ lies in $W_0$, hence in a piece $\varphi(V'\times(0,\infty)L_c)$ of $\mathcal E_0|_{W_0}$ other than $A_0\cap W_0$ (for a stratum $L_c$ of $L$).
This piece is a connected component of $A'\cap W_0$ for the piece $A'$ through $e$, open in $A'$ because $A'$ is a PL manifold with boundary (\lk{section*.1407}{Lemma\nobreakspace 13.4.12\null \nobreakspace\textup{{\textup  {(i)}}\null }}), and has dimension $a+p+\dim L_c+1$.
By pure dimensionality of $A'$, its relative spatial dimension is $\dim A'-p>a$.

\emph{Assertion~\lk{section*.1426}{\textup{{\textup  {(ii)}}\null }}.}
The map $\Theta$ is a PL homeomorphism of $W_\Gamma$ onto the open subset $\Theta(W_\Gamma)$ with inverse adding $\Gamma$, preserving $\beta$ and $u$, hence rows and dimensions.
Since $\Theta(\Gamma(z,u),z,0,u)=(0,z,0,u)$ (\lk{section*.1422}{Construction\nobreakspace 13.4.20\null \nobreakspace\textup{{\textup  {(3)}}\null }}), the image of $A_0\cap W_\Gamma$ is as displayed.
By \lk{section*.1408}{Lemma\nobreakspace 13.4.12\null \nobreakspace\textup{{\textup  {(ii)}}\null }}, $\mathcal E|_{W_\Gamma}$ is a naive coordinate-flag row germ; refining a compatible triangulation so that $\Theta$ is simplexwise affine (\lk{lemma.11.1.14}{Lemma\nobreakspace 11.1.14\null }) shows that $\widetilde{\mathcal E}=\Theta_*(\mathcal E|_{W_\Gamma})$ is a triangulated partition with unchanged relative spatial dimensions and closed relative skeleta.
Every piece meeting $W_\Gamma$ has relative spatial dimension $b$ with $a\leq b\leq n$ (\lk{section*.1407}{Lemma\nobreakspace 13.4.12\null \nobreakspace\textup{{\textup  {(i)}}\null }}).
For every such $b$, $\Theta$ commutes with $(\last_b,\beta,u)$ via the PL homeomorphism
\[
  \Theta^{(b)}(y,z,\beta,u)=\bigl(y-\last_{b-a}\Gamma(z,u),z,\beta,u\bigr)
  \qquad(y\in\R^{b-a},\ (z,u)\in V_\Gamma).
\]
If $\psi\colon V\times\Cone(M)\xrightarrow{\cong}W$ is a row chart of $\mathcal E|_{W_\Gamma}$ of spatial dimension $b$ on one row, then $\Theta\circ\psi\circ((\Theta^{(b)})^{-1}\times\id_{\Cone(M)})$ is a row chart of $\widetilde{\mathcal E}$ over $\Theta^{(b)}(V)$ (\lk{definition.13.2.16}{Definition\nobreakspace 13.2.16\null }).
If $\mathcal E$ is a coordinate-flag row germ, then $\widetilde{\mathcal E}\in\PLStrat$ by \lk{lemma.11.2.36}{Lemma\nobreakspace 11.2.36\null } and \lk{section*.1383}{Lemma\nobreakspace 13.3.3\null \nobreakspace\textup{{\textup  {(iii)}}\null }}, so $\widetilde{\mathcal E}$ is a coordinate-flag row germ by \lk{lemma.13.4.13}{Lemma\nobreakspace 13.4.13\null }.
\end{proof}

\begin{lemma}[The tangent partition is a positively homogeneous naive row germ]
\label{lem:flfam-tangent-partition}
Let $\mathcal E$, $e_0$, $A_0$, $a$, $W_\Gamma$, $\widetilde{\mathcal E}$, $p_*$, $N$, $Q$, $\mathcal F_{\mathrm{tan}}$, and $\mathcal E_{\mathrm{tan}}$ be as in \lk{construction.13.4.20}{Construction\nobreakspace 13.4.20\null }.
\begin{enumerate}[label=\textup{(\roman*)}]
  \item\ilb{item:flfam-across-row-carrier-tangent-fan-homogeneous-partition} $\mathcal F_{\mathrm{tan}}$ is a finite polyhedral fan with support $N\times Q$, and $\mathcal E_{\mathrm{tan}}$ is a positively homogeneous naive coordinate-flag row germ on $N\times Q$ over $\DCone_k\times T_{u_0}P$ compatible with $\mathcal F_{\mathrm{tan}}$, agreeing with the translate of $\widetilde{\mathcal E}|_{\ost(p_*)}$ on $\ost(p_*)-p_*$, with $\{0\}\times Q$ as a piece, every piece $\R_{>0}(T-p_*)$ having the row and relative spatial dimension of $T$, and all relative spatial dimensions at least $a$.
  \item\ilb{item:flfam-tangent-partition-conical} If every point of $W_\Gamma\setminus A_0$ is conical for $\mathcal E$ (\lk{definition.11.2.34}{Definition\nobreakspace 11.2.34\null }), then every point of $(N\times Q)\setminus(\{0\}\times Q)$ is conical for $\mathcal E_{\mathrm{tan}}$.
  If $\mathcal E$ is a coordinate-flag row germ, then $\mathcal E_{\mathrm{tan}}\in\PLStrat$.
  \item\ilb{item:flfam-tangent-partition-restriction} For every compact convex polytope $P_0\subseteq T_{u_0}P$ with nonempty interior $\operatorname{int}(P_0)$ relative to $T_{u_0}P$, the restriction $\mathcal E_{\mathrm{tan}}|_{N\times\R^a\times\operatorname{int}(P_0)}$ is a naive coordinate-flag row germ over $\DCone_k\times P_0$ with unchanged relative spatial dimensions.
\end{enumerate}
\end{lemma}
\begin{proof}[prf:flfam-tangent-partition]
\emph{Assertion~\lk{section*.1428}{\textup{{\textup  {(i)}}\null }}.}
Put $O_*=\ost(p_*)-p_*$, and let $\mathcal T$ be the translate of $\widetilde{\mathcal E}|_{\ost(p_*)}$ to $O_*$, so that $\mathcal E_{\mathrm{tan}}=\{\R_{>0}T:T\in\mathcal T\}$ (\lk{section*.1424}{Construction\nobreakspace 13.4.20\null \nobreakspace\textup{{\textup  {(5)}}\null }}).
The set $T_{u_0}P$ is a closed convex polyhedral cone of dimension $p$.
Let $G$ be the set of $v\in T_{u_0}P$ such that every defining inequality of $P$ that is strict at $u_0$ is strict at $u_0+v$; it is open in both $T_{u_0}P$ and $P-u_0$.
Every point of $\ost(p_*)$ has a positive barycentric coordinate at $p_*$, so its parameter lies in $u_0+G$.
Hence $O_*$ is open in $N\times Q$.

Every point $y\in O_*$ lies in the relative interior of a translated simplex with vertex $0$, so the half-open segment $(0,y]=\{ty:0<t\leq1\}$ lies in this relative interior, hence in one piece of $\mathcal T$.
Thus $O_*$ is stable under radial contraction, the pieces of $\mathcal T$ are unions of such segments, and $O_*$ contains an initial segment of every ray in $N\times Q$.
Hence $\mathcal F_{\mathrm{tan}}$ is a finite polyhedral fan with support $N\times Q$ (\lk{section*.1309}{Lemma\nobreakspace 11.3.3\null \nobreakspace\textup{{\textup  {(i)}}\null }}).
Suppose that $\lambda t=\lambda't'$ with $t\in T\in\mathcal T$, $t'\in T'\in\mathcal T$, and $\lambda\geq\lambda'>0$.
Then $t=(\lambda'/\lambda)t'\in(0,t']\subseteq T'$, so $T=T'$.
Hence $\mathcal E_{\mathrm{tan}}$ is a positively homogeneous partition of $N\times Q$ compatible with $\mathcal F_{\mathrm{tan}}$ and, for every $T\in\mathcal T$, $\R_{>0}T\cap O_*=T$.
Each piece $\R_{>0}T$ is the image of the connected set $(0,\infty)\times T$, hence connected.

By \lk{section*.1426}{Lemma\nobreakspace 13.4.21\null \nobreakspace\textup{{\textup  {(ii)}}\null }} and \lk{section*.1421}{Construction\nobreakspace 13.4.20\null \nobreakspace\textup{{\textup  {(2)}}\null }},
\[
  \Theta(A_0\cap W_\Gamma)=\{(0,z,0,u):(z,u)\in V_\Gamma\}
  =\{(x_{\leq c},z,\beta,u)\in\Theta(W_\Gamma):x_{\leq c}=0,\ \beta=0\}.
\]
This set is convex and contains $p_*$, so it is a piece of $\widetilde{\mathcal E}$.
Its trace on $\ost(p_*)$ translates to $O_*\cap(\{0\}\times Q)$, which is star-shaped about $0$, so this intersection is the piece of $\mathcal T$ through $0$, and its cone is $\{0\}\times Q$.

The nonempty intersections of the cones of $\mathcal F_{\mathrm{tan}}$ with the faces of the unit coordinate cubes form a locally finite complex of compact convex cells, which we triangulate (\lk{proposition.A.11.5}{Proposition\nobreakspace A.11.5\null }, \lk{proposition.A.11.13}{Proposition\nobreakspace A.11.13\null }).
Each open simplex then lies in a member of $\mathcal E_{\mathrm{tan}}$, so $\mathcal E_{\mathrm{tan}}$ is a triangulated partition.

For every $\lambda>0$, the dilation $\delta_\lambda$ is a piecewise automorphism of $\mathcal E_{\mathrm{tan}}$ preserving each row $(\DCone_k)_j\times T_{u_0}P$, and for every $y\in N\times Q$ some $\delta_\lambda$ maps a neighbourhood of $y$ into $O_*$.
Hence $\R_{>0}T$ has the row and local dimensions of $T$ (constant by \lk{section*.1407}{Lemma\nobreakspace 13.4.12\null \nobreakspace\textup{{\textup  {(i)}}\null }}), hence the relative spatial dimension of $T$, which is at least $a$ by \lk{section*.1425}{Lemma\nobreakspace 13.4.21\null \nobreakspace\textup{{\textup  {(i)}}\null }}.
For every integer $d$, \lk{section*.1408}{Lemma\nobreakspace 13.4.12\null \nobreakspace\textup{{\textup  {(ii)}}\null }} gives
\[
  \mathcal E_{\mathrm{tan}}^{\leq d}\cap O_*=\bigl(\widetilde{\mathcal E}^{\leq d}\cap\ost(p_*)\bigr)-p_*,
\]
which is closed in $O_*$.
The open sets $\delta_\lambda(O_*)$ ($\lambda>0$) cover $N\times Q$, and $\mathcal E_{\mathrm{tan}}^{\leq d}$ is invariant under dilations, so it is closed in $N\times Q$.
For row charts, let $y\in N\times Q$ lie over row $j$, and pick $\lambda>0$ with $\lambda y\in O_*$.
By \lk{section*.1408}{Lemma\nobreakspace 13.4.12\null \nobreakspace\textup{{\textup  {(ii)}}\null }}, $\widetilde{\mathcal E}|_{\ost(p_*)}$ admits a row chart at $\lambda y+p_*$, of some spatial dimension $b$, whose base lies over $u_0+G$.
Translating by $-p_*$ and conjugating by $\delta_{1/\lambda}$, which acts linearly on $(\last_b(\tilde x,\tilde z),\beta,\tilde u)$ and preserves $T_{u_0}P$, yields a row chart of $\mathcal E_{\mathrm{tan}}$ at $y$ over $\R^b\times(\DCone_k)_j\times T_{u_0}P$.

\emph{Assertion~\lk{section*.1429}{\textup{{\textup  {(ii)}}\null }}.}
Let $y\in(N\times Q)\setminus(\{0\}\times Q)$, choose $\lambda>0$ with $\lambda y\in\ost(p_*)-p_*$, and put $e=\Theta^{-1}(\lambda y+p_*)\in W_\Gamma$.
If $e\in A_0$, then $\Theta(e)=(0,z,0,u)$ for some $(z,u)\in V_\Gamma$, so $\lambda y=\Theta(e)-p_*\in\{0\}\times Q$, contrary to the choice of $y$.
Thus $e\in W_\Gamma\setminus A_0$ is conical for $\mathcal E$.
Applying \lk{section*.1339}{Lemma\nobreakspace 11.5.6\null \nobreakspace\textup{{\textup  {(i)}}\null }} and \lk{section*.1340}{Lemma\nobreakspace 11.5.6\null \nobreakspace\textup{{\textup  {(ii)}}\null }} successively to $\mathcal E|_{W_\Gamma}$, $\Theta$, restriction to $\ost(p_*)$, translation by $-p_*$, and $\delta_{1/\lambda}$ shows that $y$ is conical for $\mathcal E_{\mathrm{tan}}$.
If $\mathcal E$ is a coordinate-flag row germ, then $\widetilde{\mathcal E}\in\PLStrat$ (\lk{section*.1426}{Lemma\nobreakspace 13.4.21\null \nobreakspace\textup{{\textup  {(ii)}}\null }}), so the same dilation argument supplies basic conical charts at every $y\in N\times Q$ (including $y\in\{0\}\times Q$), giving $\mathcal E_{\mathrm{tan}}\in\PLStrat$ by \lk{lemma.11.3.11}{Lemma\nobreakspace 11.3.11\null }.

\emph{Assertion~\lk{section*.1430}{\textup{{\textup  {(iii)}}\null }}.}
By~\lk{section*.1428}{\textup{{\textup  {(i)}}\null }} and \lk{section*.1408}{Lemma\nobreakspace 13.4.12\null \nobreakspace\textup{{\textup  {(ii)}}\null }}, $\mathcal E_{\mathrm{tan}}|_{N\times\R^a\times\operatorname{int}(P_0)}$ is a naive coordinate-flag row germ over $\DCone_k\times T_{u_0}P$ on the open set $N\times\R^a\times\operatorname{int}(P_0)$.
Since $\operatorname{int}(P_0)$ is nonempty and open in $T_{u_0}P$, we have $\dim P_0=p$.
Because $\operatorname{int}(P_0)$ is open in both $P_0$ and $T_{u_0}P$, this open set is also open in $\R^n\times\DCone_k\times P_0$, relative spatial dimensions are unchanged, and shrinking row charts into $N\times\R^a\times\operatorname{int}(P_0)$ yields bases relatively open in $\R^b\times(\DCone_k)_j\times P_0$.
\end{proof}

\begin{lemma}[A linear bound on pieces near a zero-row piece]
\label{lem:flfam-carrier-bound}
Let $\mathcal E$, $e_0$, $A_0$, $a$, $c$, $\Gamma$, $W_\Gamma$, $\Theta$, $\mathcal F_{\mathrm{tan}}$, and $\mathcal E_{\mathrm{tan}}$ be as in \lk{construction.13.4.20}{Construction\nobreakspace 13.4.20\null }.
There exists a constant $C>0$ with the following two properties:
\begin{enumerate}[label=\textup{(\roman*)}]
  \item\ilb{item:flfam-across-row-carrier-uniform-head-tail-bounds-tangent-cones} on every closed cone $\sigma\in\mathcal F_{\mathrm{tan}}$ whose relative interior lies in a piece of $\mathcal E_{\mathrm{tan}}$ of relative spatial dimension $b$,
  \[
    \norm{\tilde x}_\infty\leq C\bigl(\norm{\beta}_1+\norm{\last_{b-a}\tilde x}_1\bigr);
  \]
  \item\ilb{item:flfam-carrier-bound-original-coordinates} on the open neighbourhood $W_*=\Theta^{-1}(\ost(p_*))\subseteq W_\Gamma$ of $e_0$, every $(x,\beta,u)\in W_*$ in a piece of $\mathcal E$ of relative spatial dimension $b$ satisfies
  \[
    \norm{x_{\leq c}-\Gamma(\last_a x,u)}_\infty
    \leq C\Bigl(\norm{\beta}_1+\norm[\big]{\last_{b-a}\bigl(x_{\leq c}-\Gamma(\last_a x,u)\bigr)}_1\Bigr).
  \]
\end{enumerate}
\end{lemma}
\begin{proof}[prf:flfam-carrier-bound]
Let $Q_0$ be the intersection of $Q$ with a closed cube centred at $0$, a compact convex polytope of dimension $a+p$, with interior $\operatorname{int}_Q(Q_0)\ni0$ relative to $Q$.
Consider the zero row $\R^c\times\{0\}\times Q$ of $\mathcal E_{\mathrm{tan}}$, with spatial coordinate $\tilde x\in\R^c$ and parameter $q=(\tilde z,\tilde u)\in Q$.
By \lk{section*.1407}{Lemma\nobreakspace 13.4.12\null \nobreakspace\textup{{\textup  {(i)}}\null }} for $\mathcal E_{\mathrm{tan}}$ (\lk{section*.1428}{Lemma\nobreakspace 13.4.22\null \nobreakspace\textup{{\textup  {(i)}}\null }}), its pieces form an object of $\PLStrat$, and so does the restriction $\mathcal E^0$ to $U^0=\R^c\times\operatorname{int}_Q(Q_0)$ (\lk{lemma.11.2.36}{Lemma\nobreakspace 11.2.36\null }).
Every zero-row piece of $\mathcal E_{\mathrm{tan}}$ of relative spatial dimension $b\geq a$ has dimension $b+p=(b-a)+\dim Q_0$, and its row charts have base coordinates $(\last_b(\tilde x,\tilde z),\tilde u)=(\last_{b-a}\tilde x,q)$.
Shrinking those row charts into $U^0$ by \lk{section*.1408}{Lemma\nobreakspace 13.4.12\null \nobreakspace\textup{{\textup  {(ii)}}\null }} yields row charts of $\mathcal E^0$ of spatial dimension $b-a$ with base $Q_0$.
Hence $\mathcal E^0$ is a coordinate-flag row germ of directed degree $0$ over the parameter polytope $Q_0$ in spatial dimension $c$ (\lk{definition.13.4.5}{Definition\nobreakspace 13.4.5\null }, \lk{lemma.13.2.17}{Lemma\nobreakspace 13.2.17\null }), with stratum $\{0\}\times\operatorname{int}_Q(Q_0)$ through $(0,0)$ (\lk{section*.1428}{Lemma\nobreakspace 13.4.22\null \nobreakspace\textup{{\textup  {(i)}}\null }}).
For each $0\leq d\leq c$, its relative $d$-skeleton $(\mathcal E^0)^{\leq d}$ equals $\mathcal E_{\mathrm{tan}}^{\leq d+a}\cap(\R^c\times\{0\}\times\operatorname{int}_Q(Q_0))$.

By \lk{proposition.13.4.19}{Proposition\nobreakspace 13.4.19\null } applied to $\mathcal E^0$ at the parameter $0\in Q_0$, there exist a box $D_\delta$ and a compact convex neighbourhood $K_Q\subseteq\operatorname{int}_Q(Q_0)$ of $0$ in $Q$ such that, for every $q\in K_Q$ and $0\leq d\leq c$, every $(\tilde x,0,q)\in\mathcal E_{\mathrm{tan}}^{\leq d+a}$ with $\tilde x\in D_\delta$ and $\last_d\tilde x=0$ satisfies $\tilde x=0$.
Now let $(\tilde x,0,q)\in\mathcal E_{\mathrm{tan}}^{\leq d+a}$ be arbitrary (with $q\in Q$) and assume $\last_d\tilde x=0$.
Because $K_Q$ is a neighbourhood of $0$ in $Q$, choose $\lambda>0$ so small that $\lambda\tilde x\in D_\delta$ and $\lambda q\in K_Q$.
Because $\mathcal E_{\mathrm{tan}}^{\leq d+a}$ is dilation-invariant (\lk{section*.1428}{Lemma\nobreakspace 13.4.22\null \nobreakspace\textup{{\textup  {(i)}}\null }}), we have $(\lambda\tilde x,0,\lambda q)\in\mathcal E_{\mathrm{tan}}^{\leq d+a}$ with $\last_d(\lambda\tilde x)=0$, so $\lambda\tilde x=0$ and hence $\tilde x=0$.

Let $\sigma\in\mathcal F_{\mathrm{tan}}$ have relative interior in a piece of relative spatial dimension $b$.
Then $\relint(\sigma)\subseteq\mathcal E_{\mathrm{tan}}^{\leq b}$, which is closed in $N\times Q$ (\lk{section*.1428}{Lemma\nobreakspace 13.4.22\null \nobreakspace\textup{{\textup  {(i)}}\null }}), so $\sigma\subseteq\mathcal E_{\mathrm{tan}}^{\leq b}$.
Put $h_\sigma(\tilde x,\beta,q)=\norm{\beta}_1+\norm{\last_{b-a}\tilde x}_1$.
If $h_\sigma(\tilde x,\beta,q)=0$ at a point of $\sigma$, then $\beta=0$ and $\last_{b-a}\tilde x=0$ there, so $\tilde x=0$ by the previous paragraph with $d=b-a$.
Intersecting each $\sigma\in\mathcal F_{\mathrm{tan}}$ with the closed coordinate orthants of $N\times Q$ produces finitely many pointed closed convex polyhedral cones on which $h_\sigma$ and the $\ell^1$-norm are linear.
The bound is automatic on the zero cone.
The $\ell^1$-unit section of every other such cone is a nonempty cut of a compact cube by closed half-spaces, hence a compact convex polyhedral cell (\lk{proposition.A.11.5}{Proposition\nobreakspace A.11.5\null }, \lk{proposition.A.11.7}{Proposition\nobreakspace A.11.7\null }), and the cone is generated by the finitely many vertices of this section.
Every generator $g$ with $h_\sigma(g)=0$ satisfies $\tilde x=0$.
Choose $C>0$ with $\norm{\tilde x}_\infty\leq C\,h_\sigma(g)$ at every generator $g$ with $h_\sigma(g)>0$, over the finitely many cones $\sigma$.
By the triangle inequality for nonnegative linear combinations of generators, the bound holds on all of $\sigma$, which proves~\lk{section*.1432}{\textup{{\textup  {(i)}}\null }}.

Let $(x,\beta,u)\in W_*$ lie in a piece of $\mathcal E$ of relative spatial dimension $b$, and put $v=\Theta(x,\beta,u)-p_*$.
The piece of $\mathcal E_{\mathrm{tan}}$ through $v$ has relative spatial dimension $b$ (\lk{section*.1426}{Lemma\nobreakspace 13.4.21\null \nobreakspace\textup{{\textup  {(ii)}}\null }}, \lk{section*.1408}{Lemma\nobreakspace 13.4.12\null \nobreakspace\textup{{\textup  {(ii)}}\null }}, \lk{section*.1428}{Lemma\nobreakspace 13.4.22\null \nobreakspace\textup{{\textup  {(i)}}\null }}), and it contains the relative interior of the cone $\sigma\in\mathcal F_{\mathrm{tan}}$ with $v\in\relint(\sigma)$.
The $\R^c$-coordinate of $v$ is $x_{\leq c}-\Gamma(\last_a x,u)$ and its directed coordinate is $\beta$ (\lk{section*.1422}{Construction\nobreakspace 13.4.20\null \nobreakspace\textup{{\textup  {(3)}}\null }}), so~\lk{section*.1432}{\textup{{\textup  {(i)}}\null }} at $v$ is~\lk{section*.1433}{\textup{{\textup  {(ii)}}\null }}.
\end{proof}

\begin{lemma}[Straightening an orthant boundary]
\label{lem:flfam-orthant-boundary}
For every finite nonempty set $J$, the formulas $v_i=d_i-\abs{J}^{-1}\sum_{j\in J}d_j$ and $d_i=v_i-\min_{j\in J}v_j$ define mutually inverse PL homeomorphisms $\partial[0,\infty)^J=\{d\in[0,\infty)^J:\min_{j\in J}d_j=0\}\cong\{v\in\R^J:\sum_{j\in J}v_j=0\}$.
For every $i_0\in J$, the coordinates $(v_i)_{i\in J\setminus\{i_0\}}$ parametrize this hyperplane linearly.
\end{lemma}
\begin{proof}[prf:flfam-orthant-boundary]
For $d\in\partial[0,\infty)^J$, the first formula gives $\min_j v_j=-\abs{J}^{-1}\sum_j d_j$, hence $v_i-\min_j v_j=d_i$.
Conversely, for $\sum_j v_j=0$, the second formula gives $\min_j d_j=0$ and recovers $v_i$, with $v_{i_0}=-\sum_{i\neq i_0}v_i$.
\end{proof}

\begin{hypothesis}[Fan carrier data]
\label{hyp:flfam-fan-carrier}
Let $c\geq1$, let $M$ be the support of a finite polyhedral fan in a finite-dimensional real vector space (allowing $M=\{0\}$), let $h\colon M\to\R_{\geq0}$ be positively homogeneous PL with $h^{-1}(0)=\{0\}$, put $N=\R^c\times M$, and let $Q$ be a closed convex polyhedral cone.
Let $\mathcal L$ be a finite partition of $N\times Q$ compatible with a finite polyhedral fan $\mathcal F$ on $N\times Q$, such that $\{0\}\times Q$ is contained in a single piece of $\mathcal L$, and let $\theta\colon M\to\R^r$ be positively homogeneous PL, viewed on $N$ via $\pr_M$.
Let $C>0$, and for each closed cone $\sigma\in\mathcal F$ let $d(\sigma)\in\{0,\ldots,c\}$ satisfy
\[
  \norm{x}_\infty\leq C\bigl(h(m)+\norm{\last_{d(\sigma)}x}_1\bigr)
  \qquad\bigl((x,m,q)\in\sigma\bigr).
\]
\end{hypothesis}

\begin{construction}[Box gauge and its unit section]
\label{con:flfam-box-cap}
Assume \lk{hypothesis.13.4.25}{Hypothesis\nobreakspace 13.4.25\null }.
Choose widths $\Lambda_i>C\bigl(1+\sum_{j=i+1}^c\Lambda_j\bigr)$ for $1\leq i\leq c$, and set
\[
  D=\prod_{i=1}^c[-\Lambda_i,\Lambda_i],
  \qquad
  \rho(x,m)=\max\bigl\{\max_{1\leq i\leq c}\abs{x_i}/\Lambda_i,\;h(m)\bigr\},
  \qquad
  \Sigma=\rho^{-1}(1)\subseteq N.
\]
For $x\in D$, write $J(x)=\{i\leq c:\abs{x_i}=\Lambda_i\}$ for its set of active coordinates.
\end{construction}

\begin{lemma}[Active box coordinates are trailing]
\label{lem:flfam-active-coordinates-trailing}
Assume \lk{hypothesis.13.4.25}{Hypothesis\nobreakspace 13.4.25\null }, and let $D$, $\rho$, $\Sigma$, and $J(x)$ be as in \lk{construction.13.4.26}{Construction\nobreakspace 13.4.26\null }.
For every $(x,m,q)\in(\partial D\times\{h\leq1\})\times Q$ in a cone $\sigma\in\mathcal F$, one has $\varnothing\neq J(x)\subseteq\{c-d(\sigma)+1,\ldots,c\}$; in particular $d(\sigma)\geq1$.
\end{lemma}
\begin{proof}[prf:flfam-active-coordinates-trailing]
Let $(x,m,q)\in(\partial D\times\{h\leq1\})\times Q$ lie in a cone $\sigma\in\mathcal F$.
Suppose for contradiction that some $i\in J(x)$ satisfies $i\leq c-d(\sigma)$.
Then $\last_{d(\sigma)}x$ involves only indices $j>i$, which yields the estimate
\[
  \Lambda_i=\abs{x_i}\leq\norm{x}_\infty\leq C\bigl(h(m)+\norm{\last_{d(\sigma)}x}_1\bigr)\leq C\Bigl(1+\sum_{j=i+1}^c\Lambda_j\Bigr)<\Lambda_i,
\]
a contradiction.
Hence $J(x)\subseteq\{c-d(\sigma)+1,\ldots,c\}$ and $d(\sigma)\geq1$.
\end{proof}

\begin{definition}[The fan chart hypothesis]
\label{def:flfam-fan-chart-hypothesis}
Assume \lk{hypothesis.13.4.25}{Hypothesis\nobreakspace 13.4.25\null } and let $D$, $\rho$, and $\Sigma$ be as in \lk{construction.13.4.26}{Construction\nobreakspace 13.4.26\null }.
For $(w,q)\in N\times Q$, set $d_0(w,q)=\min\{d(\sigma):(w,q)\in\sigma\in\mathcal F\}$.
Say that the \emph{fan chart hypothesis} holds at $(w_0,q_0)\in\Sigma\times Q$ if the map $(x,m,q)\mapsto(\last_{d_0(w_0,q_0)}x,q)$ has a chart at $(w_0,q_0)$ preserving $\mathcal L$ and $m$ (\lk{definition.12.1.1}{Definition\nobreakspace 12.1.1\null }).
\end{definition}

\subsection{Homogeneous evaluation}\label{sec:flfam-homogenization}

Homogeneous evaluation extends bounded piecewise-affine maps to scale zero and gives products over cones of parameters (\lk{theorem.13.4.32}{Theorem\nobreakspace 13.4.32\null }, \lk{lemma.13.4.34}{Lemma\nobreakspace 13.4.34\null }).

\begin{definition}[Homogeneous evaluation]
\label{def:flfam-homogeneous-evaluation}
Keep the notation of \lk{notation.11.1.32}{Notation\nobreakspace 11.1.32\null }.
Let $P$ be a polyhedron, let $w\colon P\to\R^a$ be a map, and let $f\colon D\to\R^b$ be a map on a subset $D\subseteq\R^a\times\R^m$.
\begin{enumerate}[label=\textup{(\arabic*)}]
  \item\ilb{item:flfam-homogeneous-evaluation-simplex-parameters} Let $m=p+1$, and let $h\colon P\to[0,1]$ and $q\colon P\to\Delta^p$ be maps with $\bigl(w(z)/h(z),\allowbreak\,\samp_{h(z)}(q(z))\bigr)\in D$ whenever $h(z)>0$.
  The \emph{homogeneous evaluation} of $f$ along $(h,w,q)$ is the map
  \[
    \widehat f\colon P\longrightarrow\R^b,
    \qquad
    \widehat f(z)=
    \left\{\begin{equations*}[l'l][t]
      h(z)\,f\bigl(w(z)/h(z),\,\samp_{h(z)}(q(z))\bigr), & h(z)>0,\\
      0, & h(z)=0.
    \end{equations*}\right.
  \]
  \item\ilb{item:flfam-homogeneous-evaluation-cone-parameters} Let $\Gamma\subseteq\R^m$ be a closed convex polyhedral cone, and let $h\colon P\to[0,\infty)$ and $q\colon P\to\Gamma$ be maps with $(w(z)/h(z),q(z)/h(z))\in D$ whenever $h(z)>0$.
  The \emph{homogeneous evaluation with cone parameter} $\widehat f\colon P\to\R^b$ is given by the same two cases, with $q(z)/h(z)$ in place of $\samp_{h(z)}(q(z))$.
\end{enumerate}
\end{definition}

\begin{definition}[Bounded piecewise-affine maps]
\label{def:flfam-declared-cells}
\emph{Bounded piecewise-affine data} on $\R^d$ consist of closed convex polyhedra $D_1,\ldots,D_N\subseteq\R^d$ ($N\geq0$), each cut out by finitely many closed affine half-spaces, and affine maps $f_\beta\colon D_\beta\to\R^b$ agreeing on every overlap $D_\beta\cap D_{\beta'}$ and satisfying $\norm{f_\beta}\leq M$ on $D_\beta$ for one constant $M\geq0$.
The data \emph{define} the map $f\colon\bigcup_{\beta=1}^N D_\beta\to\R^b$ with $f|_{D_\beta}=f_\beta$.
\end{definition}

\begin{lemma}[Homogenized affine cells]
\label{lem:flfam-homogenized-cells}
Let $(D_\beta,f_\beta)_{1\leq\beta\leq N}$ be bounded piecewise-affine data on $\R^d$ (\lk{definition.13.4.30}{Definition\nobreakspace 13.4.30\null }) with every $D_\beta$ nonempty, and let $D_\beta$ be cut out by the affine inequalities $\ell_\iota(u)+\mu_\iota\geq0$.
Let $C_\beta\subseteq\R^d\times\R$ be the closed polyhedral cone cut out by $s\geq0$ and the inequalities $\ell_\iota(v)+\mu_\iota s\geq0$ of $D_\beta$.
Then the map
\[
  F\colon\{s=0\}\cup\bigcup_{\beta=1}^N C_\beta\longrightarrow\R^b,
  \qquad
  F(v,s)=
  \left\{\begin{equations*}[l'l][t]
    s\,f_\beta(v/s), & s>0,\ (v,s)\in C_\beta,\\
    0, & s=0,
  \end{equations*}\right.
\]
is well defined and PL.
Writing $f_\beta(u)=A_\beta u+d_\beta$, it satisfies $F(v,s)=A_\beta v+d_\beta s$ on $C_\beta$.
\end{lemma}
\begin{proof}[prf:flfam-homogenized-cells]
For $s>0$, membership $(v,s)\in C_\beta$ means $v/s\in D_\beta$.
At $s=0$, it means that $v$ is a recession direction: for every $u\in D_\beta$ and every $t\geq0$, $u+tv\in D_\beta$.
Boundedness of $f_\beta$ on these rays forces $A_\beta v=0$.
Hence the formula $A_\beta v+d_\beta s$ on $C_\beta$ equals $s f_\beta(v/s)$ for $s>0$ and equals $0$ for $s=0$.
In particular, these formulas agree on positive-height overlaps and with $0$ on the hyperplane $\{s=0\}$.
Subdividing a locally finite grid of compact cubes by all the defining hyperplanes and triangulating the resulting cells makes $F$ simplexwise affine on $\{s=0\}\cup\bigcup_{\beta=1}^N C_\beta$ (\lk{proposition.A.11.5}{Proposition\nobreakspace A.11.5\null }, \lk{proposition.A.11.13}{Proposition\nobreakspace A.11.13\null }).
\end{proof}

For compact cells, the restriction of $F$ to $\{0\leq s\leq1\}\cap\bigcup_\beta C_\beta$ is the vector component of the cone map $(su,s)\mapsto(sf(u),s)$ (\lk{proposition.A.11.3}{Proposition\nobreakspace A.11.3\null }).
The lemma also treats cells with recession directions, and it extends $F$ by $0$ to the whole hyperplane $\{s=0\}$.

\begin{theorem}[PL homogenization]
\label{thm:flfam-homogeneous}
Let $P$ be a polyhedron, let $f$ be defined by bounded piecewise-affine data on $\R^a\times\R^m$ (\lk{definition.13.4.30}{Definition\nobreakspace 13.4.30\null }), and let $\widehat f\colon P\to\R^b$ be the homogeneous evaluation of $f$ along PL maps $(h,w,q)$, with simplex or cone parameter (\lk{definition.13.4.29}{Definition\nobreakspace 13.4.29\null }).
Then $\widehat f$ is PL.
\end{theorem}
\begin{proof}[prf:flfam-homogeneous]
Let $(D_\beta,f_\beta)_{1\leq\beta\leq N}$ be bounded piecewise-affine data defining $f$, discard empty cells, and let $F$ be the PL map of \lk{lemma.13.4.31}{Lemma\nobreakspace 13.4.31\null }.
In case~\lk{section*.1437}{\textup{{\textup  {(1)}}\null }} of \lk{definition.13.4.29}{Definition\nobreakspace 13.4.29\null }, put $\Lambda(z)=(w(z),\Trunc_{h(z)}(q(z)),h(z))$; in case~\lk{section*.1438}{\textup{{\textup  {(2)}}\null }}, put $\Lambda(z)=(w(z),q(z),h(z))$.
Since $(q',h')\mapsto\Trunc_{h'}(q')$ is a difference of minima of affine functions on the compact polyhedron $\Delta^p\times[0,1]$ (\lk{notation.11.1.32}{Notation\nobreakspace 11.1.32\null }, \lk{proposition.A.11.2}{Proposition\nobreakspace A.11.2\null }), $\Lambda\colon P\to\R^a\times\R^m\times\R$ is PL (\lk{section*.1241}{Lemma\nobreakspace 11.1.13\null \nobreakspace\textup{{\textup  {(ii)}}\null }}, \lk{lemma.11.1.23}{Lemma\nobreakspace 11.1.23\null }, \lk{lemma.11.1.24}{Lemma\nobreakspace 11.1.24\null }).
For $h(z)>0$, write $u(z)$ for the sample of \lk{definition.13.4.29}{Definition\nobreakspace 13.4.29\null }, so $u(z)=(w(z)/h(z),\samp_{h(z)}(q(z)))$ in case~\lk{section*.1437}{\textup{{\textup  {(1)}}\null }} and $u(z)=(w(z)/h(z),q(z)/h(z))$ in case~\lk{section*.1438}{\textup{{\textup  {(2)}}\null }}.
Since $\Trunc_h(q)=h\,\samp_h(q)$ for $h>0$ (\lk{notation.11.1.32}{Notation\nobreakspace 11.1.32\null }), in both cases $\Lambda(z)=h(z)\,(u(z),1)$ whenever $h(z)>0$.
If $h(z)>0$ and $u(z)\in D_\beta$, then $\Lambda(z)\in C_\beta$ and $F(\Lambda(z))=h(z)\,f_\beta(u(z))=\widehat f(z)$.
If $h(z)=0$, then $\Lambda(z)\in\{s=0\}$ and $F(\Lambda(z))=0=\widehat f(z)$.
Hence $\Lambda$ corestricts to a PL map into the closed subpolyhedron $\{s=0\}\cup\bigcup_{\beta=1}^N C_\beta$ (\lk{lemma.11.1.24}{Lemma\nobreakspace 11.1.24\null }), and $\widehat f=F\circ\Lambda$ is PL (\lk{section*.1241}{Lemma\nobreakspace 11.1.13\null \nobreakspace\textup{{\textup  {(ii)}}\null }}).
\end{proof}

\begin{lemma}[An idempotent compact core preserving a bounded piecewise-affine map]
\label{lem:flfam-convex-parameter-core}
Let $Q\subseteq\R^m$ be a nonempty closed convex polyhedron, fix $q_0\in Q$, and let $v\colon Q\to\R^\ell$ be a bounded map affine on each cell of a finite polyhedral subdivision $\mathcal C$ of $Q$.
Then there exist a compact convex polytope $Q_{\mathrm{cpt}}\subseteq Q$ containing $q_0$ and a PL map $c\colon Q\to Q_{\mathrm{cpt}}$, affine on each piece of a finite cover of $Q$ by closed convex polyhedra and satisfying $c\circ c=c$ and $c(q_0)=q_0$, such that, for every $q\in Q$, $v(c(q))=v(q)$ and $c(q)$ lies in the same relative cell interior of $\mathcal C$ as $q$.
\end{lemma}
\begin{proof}[prf:flfam-convex-parameter-core]
We cap the recession coordinates of a simplicial fan refining $\mathcal C$ at $1$.
Discard every empty cell of $\mathcal C$.

\emph{Step~1: a simplicial fan $\mathcal F$ refining the homogenized cells.}
Define closed convex polyhedral cones $\widehat Q$ and $\widehat C$ ($C\in\mathcal C$) in $\R^m\times\R_{\geq0}$ by imposing $s\geq0$ together with $\ell(q)+\mu s\geq0$ for each defining affine inequality $\ell(q)+\mu\geq0$ of $Q$ and of $C$, respectively (compare \lk{lemma.13.4.31}{Lemma\nobreakspace 13.4.31\null }).
Because every $C\in\mathcal C$ is nonempty, every height-zero ray of $\widehat C$ is a recession ray of $C\subseteq Q$, so $\widehat C\subseteq\widehat Q$.
Triangulate the compact section $\widehat Q\cap\{s+\norm{q}_1=1\}$ compatibly with each cell section, the intersections with the coordinate orthants, and the point $(q_0,1)/(1+\norm{q_0}_1)$ (\lk{proposition.A.11.8}{Proposition\nobreakspace A.11.8\null }).
On each orthant the level equation is affine and its hyperplane does not contain the origin, so coning the simplices gives a finite simplicial fan $\mathcal F$ in which every $\widehat C$ is a union of cones.

\emph{Step~2: the definition of $c$ and $Q_{\mathrm{cpt}}$.}
Normalize the positive-height ray generators of $\mathcal F$ as $(w,1)$ for $w\in W_{\mathrm{fin}}\subseteq Q$, noting that $q_0\in W_{\mathrm{fin}}$, and the height-zero recession generators as $(u_j,0)$ for $j\in J_{\mathrm{rec}}$.
Every $(q,1)\in Q\times\{1\}$ lies in the relative interior of a unique minimal simplicial cone $\sigma\in\mathcal F$, hence expands uniquely as
\[
  (q,1)=\Bigl(p+\sum_{j\in J_{\mathrm{rec}}}\mu_j u_j,\,1\Bigr),
\]
where $p$ is a positive convex combination of the $w\in W_{\mathrm{fin}}$ generating $\sigma$ and $\mu_j\geq0$ is positive if and only if $(u_j,0)$ generates $\sigma$.
Define
\[
  c(q)=p+\sum_{j\in J_{\mathrm{rec}}}\min(\mu_j,1)\,u_j,
  \qquad
  Q_{\mathrm{cpt}}=\operatorname{conv}(W_{\mathrm{fin}})+\sum_{j\in J_{\mathrm{rec}}}[0,1]u_j.
\]

\emph{Step~3: $c$ is an idempotent PL map preserving cells with $v\circ c=v$.}
Each recession generator $u_j$ satisfies $\ell(u_j)\geq0$ for every defining inequality $\ell(q)+\mu\geq0$ of $Q$, so $\{q_0\}\cup c(Q)\subseteq Q_{\mathrm{cpt}}\subseteq Q$.
For a convex combination $p=\sum_w\alpha_ww$ of $W_{\mathrm{fin}}$ and $t_j\in[0,1]$, the point $p+\sum_jt_ju_j$ is the convex combination of the points $w+\sum_{j\in S}u_j$ ($S\subseteq J_{\mathrm{rec}}$) with weights $\alpha_w\prod_{j\in S}t_j\prod_{j\notin S}(1-t_j)$.
Hence $Q_{\mathrm{cpt}}=\operatorname{conv}\{w+\sum_{j\in S}u_j:w\in W_{\mathrm{fin}},\,S\subseteq J_{\mathrm{rec}}\}$ is a compact convex polytope.
Because $\min(\mu_j,1)>0\iff\mu_j>0$, the formula for $c$ agrees across shared faces of $\mathcal F$, satisfies $c\circ c=c$ and $c(q_0)=q_0$, and keeps $(c(q),1)$ in the same relative cone interior $\relint(\sigma)$ as $(q,1)$, hence $c(q)$ in the same relative cell interior of $\mathcal C$ as $q$.
On each slice $\sigma_1=\{q\in Q:(q,1)\in\sigma\}$, the coordinates of $p$ and $\mu_j$ are affine in $q$.
Splitting $\sigma_1$ by the finitely many closed half-spaces $\mu_j\leq1$ and $\mu_j\geq1$ covers $Q$ by finitely many closed convex polyhedra on each of which $c$ is affine; intersecting these closed convex polyhedra with a locally finite grid of compact cubes in $\R^m$ and triangulating the resulting cells shows in particular that $c$ is PL (\lk{proposition.A.11.5}{Proposition\nobreakspace A.11.5\null }, \lk{proposition.A.11.13}{Proposition\nobreakspace A.11.13\null }).
Finally, on each cell $C\in\mathcal C$, $v|_C$ is affine and bounded, so its linear part vanishes on every recession generator $u_j$ of $C$, giving $v(c(q))=v(q)$.
\end{proof}

\begin{lemma}[Products over a cone of parameters from products over the unit section]
\label{lem:flfam-section-product}
Let $N$ be the support of a finite polyhedral fan in a finite-dimensional real vector space, let $\rho\colon N\to\R_{\geq0}$ be a positively homogeneous PL function (\lk{definition.11.3.2}{Definition\nobreakspace 11.3.2\null }) satisfying $\rho^{-1}(0)=\{0\}$, and let $Q\subseteq\R^m$ be a closed convex polyhedral cone.
Let $\lambda$ be a label map with finitely many values making $N\times Q$ a labelled polyhedron (\lk{definition.11.2.6}{Definition\nobreakspace 11.2.6\null }) such that $\lambda$ is constant on $\{0\}\times Q$ and, for every $t>0$ and every $(w,q)\in N\times Q$, $\lambda(tw,tq)=\lambda(w,q)$.
Let $\theta\colon N\to\R^d$ be a positively homogeneous PL map, and equip $N_0=N\times\{0\}\cong N$ with the label map $\lambda(-,0)$.
Suppose that on the compact unit section $L=\rho^{-1}(1)$, the projection $L\times Q\to Q$ has local products preserving $\theta|_L$ and the label loci of $\lambda|_{L\times Q}$ (\lk{definition.12.1.1}{Definition\nobreakspace 12.1.1\null }).
Then there exists a label-preserving PL homeomorphism
\[
  \Psi\colon N_0\times Q\xrightarrow{\;\cong\;}N\times Q
\]
over $Q$ fixing $\{0\}\times Q$ pointwise such that, for every $(w,q)\in N_0\times Q$,
\[
  \pr_Q\bigl(\Psi(w,q)\bigr)=q,
  \qquad
  \rho\bigl(\pr_N\Psi(w,q)\bigr)=\rho(w),
  \qquad
  \theta\bigl(\pr_N\Psi(w,q)\bigr)=\theta(w).
\]
\end{lemma}
\begin{proof}[prf:flfam-section-product]
If $N=\{0\}$, $\Psi=\id$ suffices; assume $N\neq\{0\}$, so $L$ is a nonempty compact polyhedron.

\emph{Step~1: a finite compatible fan, and $\lambda(w,c(q))=\lambda(w,q)$ for $w\in L$ and $q\in Q$.}
Let $V_N$ be the ambient finite-dimensional real vector space of $N$, and choose a closed cube $C_0\subseteq V_N\times\R^m$ containing $(0,0)$ in its interior.
Then $U_0=(N\times Q)\cap C_0$ is a compact subpolyhedron of $N\times Q$ (\lk{proposition.A.11.5}{Proposition\nobreakspace A.11.5\null }, \lk{proposition.A.11.1}{Proposition\nobreakspace A.11.1\null }), and every ray $\R_{\geq0}(w,q)\subseteq N\times Q$ meets $U_0$ in a positive initial segment.
Taking a common refinement on $N\times Q$ of a geometric triangulation in the ambient linear coordinates of $V_N\times\R^m$, a $\lambda$-compatible triangulation, and triangulations making $\rho\circ\pr_N$ and $\theta\circ\pr_N$ affine into fixed linear triangulations of $\R_{\geq0}$ and $\R^d$ (\lk{definition.11.2.6}{Definition\nobreakspace 11.2.6\null }, \lk{section*.1240}{Lemma\nobreakspace 11.1.13\null \nobreakspace\textup{{\textup  {(i)}}\null }}, \lk{section*.1241}{Lemma\nobreakspace 11.1.13\null \nobreakspace\textup{{\textup  {(ii)}}\null }}, \lk{lemma.11.1.14}{Lemma\nobreakspace 11.1.14\null }), then restricting to a finite subcomplex covering $U_0$ (\lk{lemma.11.1.5}{Lemma\nobreakspace 11.1.5\null }) and refining so that $U_0$ and $\{(0,0)\}$ are subcomplexes (\lk{proposition.A.11.8}{Proposition\nobreakspace A.11.8\null }), yields a finite geometric triangulation $K_0$ of $U_0$ compatible with $\lambda|_{U_0}$ in which $(0,0)$ is a vertex and $\rho\circ\pr_N$, $\theta\circ\pr_N$ are affine on every simplex.
By \lk{section*.1309}{Lemma\nobreakspace 11.3.3\null \nobreakspace\textup{{\textup  {(i)}}\null }} applied to $K_0$ at $(0,0)$, the tangent cones $C_\tau=\R_{\geq0}\tau$ over the simplices $\tau\in K_0$ containing $(0,0)$ form a finite fan $\mathcal F_0$ of closed convex polyhedral cones whose support is all of $N\times Q$.
For every such $\tau$ and every $(w,q)\in\relint C_\tau$, all sufficiently small $t>0$ satisfy $t(w,q)\in\relint\tau$, so scale invariance of $\lambda$ makes $\lambda$ constant on $\relint C_\tau$.
Likewise, because $\rho\circ\pr_N$ and $\theta\circ\pr_N$ are positively homogeneous (\lk{definition.11.3.2}{Definition\nobreakspace 11.3.2\null }) and vanish at $(0,0)$, their affine restrictions to $\tau$ are linear and extend linearly to $C_\tau$.

List finitely many linear functionals $a_\alpha(w)+b_\alpha(q)$ ($\alpha\in J$) cutting out all cones of $\mathcal F_0$.
For each $\alpha\in J$, pick $B_\alpha>\sup_{w\in L}\abs{a_\alpha(w)}$ and define the bounded PL map $v\colon Q\to\R^J$ by $v_\alpha(q)=\max(-B_\alpha,\min(B_\alpha,b_\alpha(q)))$, which is affine on each cell of the finite polyhedral subdivision of $Q$ cut out by the hyperplanes $b_\alpha(q)=\pm B_\alpha$ with $b_\alpha\neq0$.
Applying \lk{lemma.13.4.33}{Lemma\nobreakspace 13.4.33\null } to $Q$, $q_0=0$, and $v$ yields a compact convex polytope $Q_{\mathrm{cpt}}\subseteq Q$ containing $0$ and a PL map $c\colon Q\to Q_{\mathrm{cpt}}$, affine on finitely many closed convex polyhedra covering $Q$, such that, for every $q\in Q$, $v(c(q))=v(q)$.
For every $w\in L$, $q\in Q$, and $\alpha\in J$, the equality $v_\alpha(c(q))=v_\alpha(q)$ forces $a_\alpha(w)+b_\alpha(c(q))$ and $a_\alpha(w)+b_\alpha(q)$ to have the same sign (positive, zero, or negative).
Hence $(w,c(q))$ and $(w,q)$ belong to the same closed cones of $\mathcal F_0$, therefore to the same relative cone interior, and satisfy $\lambda(w,c(q))=\lambda(w,q)$.

\emph{Step~2: a product $\Phi$ over the core $Q_{\mathrm{cpt}}$.}
A chart of $L\times Q\to Q$ over an open subset $Q'\subseteq Q$ commutes with the projections to $Q'$, so it restricts to a chart of $L\times Q_{\mathrm{cpt}}\to Q_{\mathrm{cpt}}$ over $Q'\cap Q_{\mathrm{cpt}}$ (\lk{lemma.11.1.24}{Lemma\nobreakspace 11.1.24\null }, \lk{definition.11.1.16}{Definition\nobreakspace 11.1.16\null }).
These restrictions preserve $\theta|_L$ and the label loci of $\lambda|_{L\times Q_{\mathrm{cpt}}}$.
The compact convex polytope $Q_{\mathrm{cpt}}$ is PL contractible to $0$ (\lk{lemma.12.1.5}{Lemma\nobreakspace 12.1.5\null }, \lk{definition.12.1.11}{Definition\nobreakspace 12.1.11\null }).
Write $L_0=L\times\{0\}$ with the label map $\lambda(-,0)$.
By \lk{theorem.12.1.12}{Theorem\nobreakspace 12.1.12\null } applied to $L\times Q_{\mathrm{cpt}}\to Q_{\mathrm{cpt}}$ at $0$, there is a label-preserving PL homeomorphism
\[
  \Phi\colon L_0\times Q_{\mathrm{cpt}}\xrightarrow{\;\cong\;}L\times Q_{\mathrm{cpt}},
  \qquad
  \Phi(w,y)=\bigl(\Phi_y(w),y\bigr),
\]
with $\Phi_0=\id_L$ and, for every $(w,y)\in L_0\times Q_{\mathrm{cpt}}$, $\theta(\Phi_y(w))=\theta(w)$.

\emph{Step~3: the radial extension $\Psi$ preserves $\rho$, $\theta$, and $\lambda$.}
Define $\Psi\colon N_0\times Q\to N\times Q$ by $\Psi(0,q)=(0,q)$ and
\[
  \Psi(w,q)=\Bigl(\rho(w)\,\Phi_{c(q/\rho(w))}\bigl(w/\rho(w)\bigr),\,q\Bigr)
  \qquad(w\neq0),
\]
and define $\Psi^{-1}$ by the same formula with $\Phi_y^{-1}$ in place of $\Phi_y$.
Because $\rho\circ\Phi_y=1$ on $L$, the maps $\Psi$ and $\Psi^{-1}$ are mutually inverse bijections over $Q$ fixing $\{0\}\times Q$ pointwise.
By positive homogeneity of $\rho$ and $\theta$, both maps preserve $\rho$ and $\theta$.
On $\{0\}\times Q$ they preserve $\lambda$ because $\lambda$ is constant there; for $w\neq0$, positive scale invariance, Step~1, and Step~2 yield
\begin{equations*}[rCl]
  \lambda\bigl(\Psi(w,q)\bigr)
  & = & \lambda\Bigl(\Phi_{c(q/\rho(w))}\bigl(w/\rho(w)\bigr),\,q/\rho(w)\Bigr)
        =\lambda\Bigl(\Phi_{c(q/\rho(w))}\bigl(w/\rho(w)\bigr),\,c(q/\rho(w))\Bigr)\\
  & = & \lambda\bigl(w/\rho(w),\,0\bigr)
        =\lambda(w,0).
\end{equations*}

\emph{Step~4: $\Psi$ and $\Psi^{-1}$ are PL.}
On $L\times Q$, the map $f(u,y)=\Phi_{c(y)}(u)$ is bounded because $f(L\times Q)\subseteq L$ and $L$ is compact.
Choose finite geometric triangulations of the source and the target of $\Phi$ in the ambient linear coordinates of $V_N\times\R^m$, and refine the source so that $\Phi$ is affine on every simplex (\lk{lemma.11.1.12}{Lemma\nobreakspace 11.1.12\null }, \lk{lemma.11.1.14}{Lemma\nobreakspace 11.1.14\null }).
Choose also a finite geometric triangulation of $L\subseteq V_N$ (\lk{proposition.A.11.8}{Proposition\nobreakspace A.11.8\null }).
Pulling back the defining closed affine half-spaces of each geometric simplex of $L\times Q_{\mathrm{cpt}}$ along the affine map $(u,y)\mapsto(u,c(y))$ on each product of a geometric simplex of $L$ with one of the finitely many closed convex polyhedra covering $Q$ on which $c$ is affine yields finitely many closed convex polyhedra covering $L\times Q$ on each of which $f$ is affine, expressing $f$ by bounded piecewise-affine data (\lk{definition.13.4.30}{Definition\nobreakspace 13.4.30\null }).
By \lk{theorem.13.4.32}{Theorem\nobreakspace 13.4.32\null } with cone parameter $q\in Q$ and mass $\rho(w)$, the map $\pr_N\Psi$ is PL on $N_0\times Q$, including at $w=0$.
Replacing $\Phi$ by $\Phi^{-1}$ shows that $\pr_N\Psi^{-1}$ is PL on $N\times Q$.
\end{proof}

\begin{lemma}[Integrating local products on a homogeneous fan]
\label{lem:flfam-fan-integration}
Assume \lk{hypothesis.13.4.25}{Hypothesis\nobreakspace 13.4.25\null }, let $D$, $\rho$, and $\Sigma$ be as in \lk{construction.13.4.26}{Construction\nobreakspace 13.4.26\null }, and let $\mathcal L_0$ be the partition of $N$ into the nonempty sets $\{w\in N:(w,0)\in S\}$ with $S\in\mathcal L$.
If the fan chart hypothesis holds at every point of $\Sigma\times Q$ (\lk{definition.13.4.28}{Definition\nobreakspace 13.4.28\null }), then there exists an $\mathcal L$-preserving PL homeomorphism
\[
  \Psi\colon(N,\mathcal L_0)\times Q\xrightarrow{\;\cong\;}(N\times Q,\mathcal L)
\]
over $Q$ fixing $\{0\}\times Q$ pointwise and satisfying, for every $(w,q)\in N\times Q$,
\[
  \rho\bigl(\pr_N\Psi(w,q)\bigr)=\rho(w),
  \qquad
  \theta\bigl(\pr_N\Psi(w,q)\bigr)=\theta(w).
\]
\end{lemma}
\begin{proof}[prf:flfam-fan-integration]
Fix $(w_0,q_0)=(x_0,m_0,q_0)\in\Sigma\times Q$, and set $d_0=d_0(w_0,q_0)$.
We show that $\Sigma\times Q\to Q$ has a local product at $(w_0,q_0)$ preserving $\mathcal L$ and $\theta|_\Sigma$ (\lk{definition.12.1.1}{Definition\nobreakspace 12.1.1\null }).
Shrink the ambient chart supplied by the fan chart hypothesis to a PL homeomorphism $\phi\colon V\times(U_{\mathrm{tail}}\times J_Q)\xrightarrow{\cong}O\subseteq N\times Q$ over $(\last_{d_0}x,q)$ preserving $\mathcal L$, with a PL map $u_M\colon V\to M$ such that $m=u_M(v)$ on $\phi(v,z,q)$, so that $h(m)$ and $\theta(m)$ depend only on $v$.
The entries of $z=\last_{d_0}x$ are written $z_i=x_i$ for $c-d_0<i\leq c$.
Shrinking $V$, $U_{\mathrm{tail}}$, and $J_Q$ further, we may assume that, for every $j\in\{1,\ldots,c\}\setminus J(x_0)$, $\abs{x_j}<\Lambda_j$ on $O$.
When $J(x_0)\neq\varnothing$, picking $\sigma_0\in\mathcal F$ containing $(w_0,q_0)$ with $d(\sigma_0)=d_0$ gives $J(x_0)\subseteq\{c-d_0+1,\ldots,c\}$ by \lk{lemma.13.4.27}{Lemma\nobreakspace 13.4.27\null }, so every active coordinate $x_i$ ($i\in J(x_0)$) is the entry $z_i$ of $z\in U_{\mathrm{tail}}$.
On $O$, the equation $\rho(x,m)=1$ becomes
\[
  \left\{\begin{equations*}[l'l][t]
    \max\Bigl\{\max_{i\in J(x_0)}\abs{z_i}/\Lambda_i,\;h\bigl(u_M(v)\bigr)\Bigr\}=1, & J(x_0)\neq\varnothing,\\
    h\bigl(u_M(v)\bigr)=1, & J(x_0)=\varnothing.
  \end{equations*}\right.
\]
In either case, this equation depends only on $(v,z)\in V\times U_{\mathrm{tail}}$ and cuts out a closed subpolyhedron $\widetilde V\subseteq V\times U_{\mathrm{tail}}$ (\lk{lemma.11.1.24}{Lemma\nobreakspace 11.1.24\null }).
Restricting $\phi$ to $\widetilde V\times J_Q$ gives a chart of $\Sigma\times Q\to Q$ over $J_Q$ preserving $\mathcal L$ and $\theta|_\Sigma$.

Because $(w_0,q_0)\in\Sigma\times Q$ was arbitrary, \lk{lemma.13.4.34}{Lemma\nobreakspace 13.4.34\null } applies to $\Sigma\times Q\to Q$ (with the canonical label map $N\times Q\to\mathcal L$) and yields $\Psi$.
\end{proof}

\begin{lemma}[Tangent data are fan carrier data]
\label{lem:flfam-tangent-fan-carrier-data}
Let $\mathcal E$, $e_0$, $A_0$, $a$, $c$, $N$, $Q$, $\mathcal F_{\mathrm{tan}}$, and $\mathcal E_{\mathrm{tan}}$ be as in \lk{construction.13.4.20}{Construction\nobreakspace 13.4.20\null }, and let $C>0$ be the constant of \lk{lemma.13.4.23}{Lemma\nobreakspace 13.4.23\null }.
Write $M=\DCone_k$ with $h(\beta)=\norm{\beta}_1$ (or, after transporting along $\DCone_k\cong\DCone_k^{\mathrm{cum}}$ of \lk{notation.13.2.21}{Notation\nobreakspace 13.2.21\null }, $M=\DCone_k^{\mathrm{cum}}$ with $h(\alpha)=\alpha_1$, setting $h(0)=0$ if $k=0$), and put $\theta=\id_M$ ($\theta=0$ if $k=0$).
For every closed cone $\sigma\in\mathcal F_{\mathrm{tan}}$, let $b(\sigma)$ be the relative spatial dimension of the piece of $\mathcal E_{\mathrm{tan}}$ containing $\relint(\sigma)$, and set $d(\sigma)=b(\sigma)-a$.
Then:
\begin{enumerate}[label=\textup{(\roman*)}]
  \item\ilb{item:flfam-tangent-fan-carrier-data-hyp} the data $(c,M,h,Q,\mathcal E_{\mathrm{tan}},\mathcal F_{\mathrm{tan}},\theta,C,d)$ satisfy \lk{hypothesis.13.4.25}{Hypothesis\nobreakspace 13.4.25\null };
  \item\ilb{item:flfam-tangent-fan-carrier-data-d0} for every $(w^*,q^*)\in\Sigma\times Q$ (\lk{construction.13.4.26}{Construction\nobreakspace 13.4.26\null }) lying in a piece $S_1$ of $\mathcal E_{\mathrm{tan}}$ of relative spatial dimension $b_1$, one has $d_0(w^*,q^*)=b_1-a$ (\lk{definition.13.4.28}{Definition\nobreakspace 13.4.28\null }).
\end{enumerate}
\end{lemma}
\begin{proof}[prf:flfam-tangent-fan-carrier-data]
\emph{Assertion~\lk{section*.1444}{\textup{{\textup  {(i)}}\null }}.}
Each condition of \lk{hypothesis.13.4.25}{Hypothesis\nobreakspace 13.4.25\null } holds as follows:
\begin{enumerate}[label=\textup{(\arabic*)}]
  \item $M$ is the support of the finite fan of its closed faces ($\{0\}$ if $k=0$), $Q=\R^a\times T_{u_0}P$ is a closed convex polyhedral cone, and $\theta$ is linear, hence positively homogeneous PL;
  \item $h$ is linear on $M$ with $h^{-1}(0)=\{0\}$ (\lk{lemma.13.4.4}{Lemma\nobreakspace 13.4.4\null });
  \item by \lk{section*.1428}{Lemma\nobreakspace 13.4.22\null \nobreakspace\textup{{\textup  {(i)}}\null }}, $\mathcal E_{\mathrm{tan}}$ is a finite positively homogeneous partition of $N\times Q$ compatible with $\mathcal F_{\mathrm{tan}}$, having $\{0\}\times Q$ as a piece;
  \item by \lk{section*.1407}{Lemma\nobreakspace 13.4.12\null \nobreakspace\textup{{\textup  {(i)}}\null }} and \lk{section*.1428}{Lemma\nobreakspace 13.4.22\null \nobreakspace\textup{{\textup  {(i)}}\null }}, every cone $\sigma\in\mathcal F_{\mathrm{tan}}$ satisfies $a\leq b(\sigma)\leq n$, so $d(\sigma)\in\{0,\ldots,c\}$;
  \item the carrier bound on every $\sigma\in\mathcal F_{\mathrm{tan}}$ is \lk{section*.1432}{Lemma\nobreakspace 13.4.23\null \nobreakspace\textup{{\textup  {(i)}}\null }} (with $\norm{\beta}_1=h(\alpha)$ in $\DCone_k^{\mathrm{cum}}$ by \lk{lemma.13.4.4}{Lemma\nobreakspace 13.4.4\null }).
\end{enumerate}

\emph{Assertion~\lk{section*.1445}{\textup{{\textup  {(ii)}}\null }}.}
Let $\sigma^*\in\mathcal F_{\mathrm{tan}}$ be the unique cone with $(w^*,q^*)\in\relint(\sigma^*)$; then $\relint(\sigma^*)\subseteq S_1$, giving $b(\sigma^*)=b_1$ and $d_0(w^*,q^*)\leq b_1-a$.
Conversely, for every closed cone $\sigma\in\mathcal F_{\mathrm{tan}}$ containing $(w^*,q^*)$, we have $\relint(\sigma)\subseteq\mathcal E_{\mathrm{tan}}^{\leq b(\sigma)}$, which is closed in $N\times Q$ by \lk{section*.1428}{Lemma\nobreakspace 13.4.22\null \nobreakspace\textup{{\textup  {(i)}}\null }}.
Hence $(w^*,q^*)\in\sigma\subseteq\mathcal E_{\mathrm{tan}}^{\leq b(\sigma)}$, so $b_1\leq b(\sigma)$ and $b_1-a\leq d(\sigma)$, giving $d_0(w^*,q^*)=b_1-a$.
\end{proof}

\begin{lemma}[The slice of an integrated fan is a positively homogeneous partition]
\label{lem:flfam-fan-slice}
In the setting of \lk{lemma.13.4.36}{Lemma\nobreakspace 13.4.36\null }, for every piece $S\in\mathcal E_{\mathrm{tan}}$, set $T_S=\{w\in N:(w,0)\in S\}$.
Let $\mathcal L_0$ be the partition of $N$ into the nonempty sets $T_S$, and suppose $\Psi\colon(N,\mathcal L_0)\times Q\xrightarrow{\cong}(N\times Q,\mathcal E_{\mathrm{tan}})$ is an $\mathcal E_{\mathrm{tan}}$-preserving PL homeomorphism over $Q$ fixing $\{0\}\times Q$ pointwise and preserving $\pr_M$.
\begin{enumerate}[label=\textup{(\roman*)}]
  \item\ilb{item:flfam-fan-slice-triangulated} Each $T_S$ is nonempty and connected with $\Psi(T_S\times Q)=S$ and $T_{\{0\}\times Q}=\{0\}$, and $\mathcal N=\{T_S:S\in\mathcal E_{\mathrm{tan}}\}$ is a positively homogeneous triangulated partition of $N$ such that $\Psi\colon(N\times Q,\mathcal N\times Q)\xrightarrow{\cong}(N\times Q,\mathcal E_{\mathrm{tan}})$ is a piecewise isomorphism.
  \item\ilb{item:flfam-fan-slice-conical} If moreover $\mathcal E_{\mathrm{tan}}\in\PLStrat$, then $\mathcal N\in\PLStrat$ is a positively homogeneous coordinate-flag row germ on $\R^c\times M$ over $M\times\{\bullet\}$ (\lk{definition.13.4.5}{Definition\nobreakspace 13.4.5\null }) with zero-row stratum $\{(0,0)\}$.
\end{enumerate}
\end{lemma}
\begin{proof}[prf:flfam-fan-slice]
\emph{Assertion~\lk{section*.1447}{\textup{{\textup  {(i)}}\null }}.}
Because $\Psi$ is a bijection over $Q$ preserving every piece $S\in\mathcal E_{\mathrm{tan}}$, we have $\Psi(T_S\times Q)=S$, so $T_S=\pr_N\Psi^{-1}(S)$ is nonempty and connected.
Since $\mathcal E_{\mathrm{tan}}$ is positively homogeneous with central piece $\{0\}\times Q$ (\lk{section*.1428}{Lemma\nobreakspace 13.4.22\null \nobreakspace\textup{{\textup  {(i)}}\null }}), $\mathcal N=\{T_S:S\in\mathcal E_{\mathrm{tan}}\}$ is a positively homogeneous partition of $N$ into nonempty connected subsets with $T_{\{0\}\times Q}=\{0\}$.
Thus $\Psi\colon(N\times Q,\mathcal N\times Q)\xrightarrow{\cong}(N\times Q,\mathcal E_{\mathrm{tan}})$ is a piecewise isomorphism, so $(N\times Q,\mathcal N\times Q)$ is a triangulated partition (\lk{definition.11.1.6}{Definition\nobreakspace 11.1.6\null }, \lk{definition.11.2.5}{Definition\nobreakspace 11.2.5\null }).
Because $N\times\{0\}=\pr_Q^{-1}(\{0\})$ is a closed subpolyhedron of $N\times Q$ (\lk{lemma.11.1.24}{Lemma\nobreakspace 11.1.24\null }), taking a common refinement of a triangulation of $N\times Q$ compatible with $\mathcal N\times Q$ and a triangulation containing $N\times\{0\}$ as a subcomplex (\lk{section*.1240}{Lemma\nobreakspace 11.1.13\null \nobreakspace\textup{{\textup  {(i)}}\null }}) and restricting to $N\times\{0\}$ shows that $(N,\mathcal N)$ is a triangulated partition.

\emph{Assertion~\lk{section*.1448}{\textup{{\textup  {(ii)}}\null }}.}
Assume $\mathcal E_{\mathrm{tan}}\in\PLStrat$.
By~\lk{section*.1447}{\textup{{\textup  {(i)}}\null }}, every piece $T_S$ of $\mathcal N$ is nonempty and connected, with $\Psi(T_S\times Q)=S$.
Choose an open box $U_Q\subseteq\relint(Q)$ in linear coordinates of the span of $Q$, with $U_Q=\{0\}$ when $a+p=0$.
It is open in $Q$ and PL homeomorphic to $\R^{a+p}$, so restricting $\Psi$ over $U_Q$ gives $\mathcal N\in\PLStrat$ by \lk{lemma.11.2.36}{Lemma\nobreakspace 11.2.36\null } and \lk{lemma.11.3.9}{Lemma\nobreakspace 11.3.9\null }.
Because $\{0\}\times Q$ is a stratum of $\mathcal E_{\mathrm{tan}}$ and $\Psi$ preserves $\pr_M$, $\{(0,0)\}$ is a zero-row stratum of $\mathcal N$, $\mathcal N$ refines the rows $M_j$, and $\dim T_S-j=\dim S-a-p-j=b-a\in\{0,\ldots,c\}$ when $S$ has relative spatial dimension $b$.

Fix $0\leq j\leq k$, a stratum $T=T_S$ of $\mathcal N$ over $M_j$ (with $S$ of relative spatial dimension $b\in\{a,\ldots,n\}$), and $w_0=(\tilde x_0,m_*)\in T$.
By \lk{section*.1428}{Lemma\nobreakspace 13.4.22\null \nobreakspace\textup{{\textup  {(i)}}\null }}, $(\mathcal E_{\mathrm{tan}})_{M_j\times T_{u_0}P}$ has a row chart $\varphi\colon V_1\times\Cone(L_1)\xrightarrow{\cong}O_1$ at $(w_0,0)$ of spatial dimension $b$ over a connected relatively open $V_1\subseteq\R^{b-a}\times M_j\times Q$ in the coordinates $(\last_{b-a}\tilde x,m,q)$.
Shrink $V_1$ around $(\last_{b-a}\tilde x_0,m_*,0)$ to a product $V_0\times V_Q$ with $V_0\subseteq\R^{b-a}\times M_j$ connected and relatively open and $V_Q\subseteq Q$ relatively open around $0$, and replace $\varphi$ and $O_1$ by the restricted chart and its image.
Substituting $(y,m)\mapsto(y,m,0)$ into $\varphi$ via \lk{lemma.11.2.45}{Lemma\nobreakspace 11.2.45\null } yields a row chart $V_0\times\Cone(L_1)\xrightarrow{\cong}\mathcal N_{M_j}|_{O_1\cap\{q=0\}}$ at $w_0$ of spatial dimension $b-a$, because every stratum $S'$ of $(\mathcal E_{\mathrm{tan}})_{M_j\times T_{u_0}P}$ meets $\{q=0\}$ in the single stratum $T_{S'}$ of $\mathcal N_{M_j}$.
The zero section of this row chart makes $(\last_{b-a}\tilde x,m)|_T$ a local PL homeomorphism, so $\mathcal N$ is a positively homogeneous coordinate-flag row germ on $\R^c\times M$ over $M\times\{\bullet\}$ (\lk{definition.13.4.5}{Definition\nobreakspace 13.4.5\null }).
\end{proof}

\begin{theorem}[Flag Structure Theorem]
\label{thm:flfam-flag-structure-proto}
Let $n,k\geq0$, let $P$ be a parameter polytope of dimension $p$ (\lk{definition.11.2.39}{Definition\nobreakspace 11.2.39\null }), let $X\in\{\DCone_k,\DCone_k^{\mathrm{cum}},\DSt{k}\}$ have rows $X_0,\ldots,X_k$ (\lk{notation.13.2.21}{Notation\nobreakspace 13.2.21\null }, \lk{definition.11.4.4}{Definition\nobreakspace 11.4.4\null }), let $\Omega\subseteq\R^n$ be an open box (\lk{notation.13.2.2}{Notation\nobreakspace 13.2.2\null }), and let $U\subseteq\Omega\times X\times P$ be open.
Let $\mathcal E$ be a row-refining triangulated partition of $U$ (\lk{notation.13.2.22}{Notation\nobreakspace 13.2.22\null }) whose row restrictions $(U_j,\mathcal E_j)$ ($0\leq j\leq k$) each satisfy piecewise open-skeleton submersion (\lk{definition.13.2.19}{Definition\nobreakspace 13.2.19\null }).
Then the following three conditions are equivalent:
\begin{enumerate}[label=\textup{(\alph*)}]
  \item\ilb{item:flfam-flag-structure-frontier}
    $\mathcal E$ satisfies the frontier condition in $U$ (\lk{definition.13.2.24}{Definition\nobreakspace 13.2.24\null });
  \item\ilb{item:flfam-flag-structure-closed-skeleta}
    for every integer $d$, the relative skeleton $\mathcal E^{\leq d}$ (\lk{notation.13.2.22}{Notation\nobreakspace 13.2.22\null }) is closed in $U$;
  \item\ilb{item:flfam-flag-structure-conical}
    $(U,\mathcal E)\in\PLStrat$ and, for every $0\leq j\leq k$, every point of $U_j$ admits a row chart of the row restriction $\mathcal E_j$ with base $S=X_j\times P$ (\lk{definition.13.2.16}{Definition\nobreakspace 13.2.16\null })---that is, $\mathcal E$ is a coordinate-flag row germ (\lk{definition.13.4.5}{Definition\nobreakspace 13.4.5\null }).
\end{enumerate}
When~\lk{section*.1450}{\textup{{\textup  {(a)}}\null }}--\lk{section*.1452}{\textup{{\textup  {(c)}}\null }} hold, writing $s\colon\R^n\times X\times P\to X$ for the projection:
\begin{enumerate}[label=\textup{(\alph*)}, start=4]
  \item\ilb{item:flfam-flag-structure-across-row-product}
    At every point $e_0=(x_0,s_0,u_0)\in U$ lying in a stratum $A_0$ of relative spatial dimension $a$, there exist an open neighbourhood $W\subseteq U$ of $e_0$, a connected relatively open convex neighbourhood $V\subseteq\R^a\times P$ of $(\last_a x_0,u_0)$, an object $F\in\PLStrat$, a PL map $\sigma\colon F\to X$, and a stratified PL isomorphism
    \[
      H\colon F\times V\xrightarrow{\;\cong\;}\mathcal E|_W
    \]
    satisfying $(\last_a x,\pr_P)\circ H=\pr_V$ and $s\circ H=\sigma\circ\pr_F$.
  \item\ilb{item:flfam-flag-structure-homogeneous-fibre}
    If $X\in\{\DCone_k,\DCone_k^{\mathrm{cum}}\}$ and $s_0=0$, then $W,V,F,H,\sigma$ in~\lk{section*.1453}{\textup{{\textup  {(d)}}\null }} may be chosen so that $F$ is an open neighbourhood of $(0,0)$ in a positively homogeneous coordinate-flag row germ $\mathcal N$ on $\R^{n-a}\times X$ over $X\times\{\bullet\}$ with zero-row stratum $\{(0,0)\}$, $\sigma=\pr_X|_F$, and $H(0,0,z,u)=(\Gamma(z,u),z,0,u)$ for a PL map $\Gamma\colon V\to\R^{n-a}$ whose graph $\{(\Gamma(z,u),z,0,u):(z,u)\in V\}$ equals $A_0\cap W$.
  \item\ilb{item:flfam-flag-structure-skeleta-and-open}
    For every $-1\leq d\leq n$, $\mathcal E^{\leq d}$ is a closed subpolyhedron of $U$ belonging to $\PLStrat$; and for every open subset $W\subseteq U$ (in particular every open parameter restriction), the component restriction $\mathcal E|_W$ satisfies~\lk{section*.1450}{\textup{{\textup  {(a)}}\null }}--\lk{section*.1454}{\textup{{\textup  {(e)}}\null }} with unchanged relative spatial dimensions $a(C)=a(A)$ on every connected component $C$ of $A\cap W$ and $(\mathcal E|_W)^{\leq d}=\mathcal E^{\leq d}\cap W$.
\end{enumerate}
\end{theorem}
\begin{proof}[prf:flfam-flag-structure-proto]
\emph{Step~0: rowwise row charts and local injectivity.}
By \lk{lemma.13.2.23}{Lemma\nobreakspace 13.2.23\null }, for every $0\leq j\leq k$ the base $S_j=X_j\times P$ is a nonempty connected PL manifold with boundary of dimension $j+p$, $U_j$ is open in $\Omega\times S_j$, and $(U_j,\mathcal E_j)$ is a triangulated partition.
Applying \lk{lemma.13.2.20}{Lemma\nobreakspace 13.2.20\null } to each $(U_j,\mathcal E_j)$ yields $(U_j,\mathcal E_j)\in\PLStrat$ and a row chart of $\mathcal E_j$ at every point of $U_j$ of spatial dimension equal to its piece's relative spatial dimension $a(A)\in\{0,\ldots,n\}$.
For $A\in\mathcal E_j$, $(\last_{a(A)},\pr_{S_j})|_A\colon A\to\R^{a(A)}\times S_j$ is a local PL homeomorphism (\lk{lemma.13.2.17}{Lemma\nobreakspace 13.2.17\null }), so its composite with the inclusion into $\R^{a(A)}\times X\times P$ is locally injective.

\emph{Step~1: \lk{section*.1450}{\textup{{\textup  {(a)}}\null }}$\;\Rightarrow\;$\lk{section*.1451}{\textup{{\textup  {(b)}}\null }}.}
Immediate from \lk{section*.1402}{Lemma\nobreakspace 13.4.10\null \nobreakspace\textup{{\textup  {(ii)}}\null }} using Step~0.

\emph{Step~2: \lk{section*.1452}{\textup{{\textup  {(c)}}\null }}$\;\Rightarrow\;$\lk{section*.1450}{\textup{{\textup  {(a)}}\null }}.}
Immediate from \lk{proposition.11.2.31}{Proposition\nobreakspace 11.2.31\null } (\lk{section*.1297}{Proposition\nobreakspace 11.2.31\null \nobreakspace\textup{{\textup  {(ii)}}\null }}).

\emph{Step~3: \lk{section*.1451}{\textup{{\textup  {(b)}}\null }}$\;\Rightarrow\;$\lk{section*.1452}{\textup{{\textup  {(c)}}\null }}, \lk{section*.1453}{\textup{{\textup  {(d)}}\null }}, and \lk{section*.1454}{\textup{{\textup  {(e)}}\null }} by one lexicographic induction.}
Assume~\lk{section*.1451}{\textup{{\textup  {(b)}}\null }}; by Step~0, $\mathcal E$ is a naive coordinate-flag row germ on $U$ (\lk{definition.13.4.11}{Definition\nobreakspace 13.4.11\null }).
We use \lk{lemma.13.4.9}{Lemma\nobreakspace 13.4.9\null }, which needs no conicality of $\mathcal E$, in the following form, called \emph{product-only polytope absorption}: in row-reduction coordinates at $s_0\in X_j$ (\lk{lemma.13.4.7}{Lemma\nobreakspace 13.4.7\null }), if the transported naive row germ $\mathcal E'$ over $\DCone_{k-j}\times(P\times P_{\mathrm{row}})$ (\lk{section*.1409}{Lemma\nobreakspace 13.4.12\null \nobreakspace\textup{{\textup  {(iii)}}\null }}) admits a stratified PL isomorphism $H'\colon F'\times V'\xrightarrow{\cong}\mathcal E'|_{W'}$ as in that lemma, then the resulting $H\colon F\times V\xrightarrow{\cong}\mathcal E|_W$ satisfies~\lk{section*.1453}{\textup{{\textup  {(d)}}\null }} with $\sigma=\sigma_{\mathrm{row}}$ and $V$ convex, and in particular makes $e_0$ conical for $\mathcal E$ (\lk{section*.1339}{Lemma\nobreakspace 11.5.6\null \nobreakspace\textup{{\textup  {(i)}}\null }}, \lk{section*.1340}{Lemma\nobreakspace 11.5.6\null \nobreakspace\textup{{\textup  {(ii)}}\null }}).

For every $(c,k)\in\Z_{\geq0}^2$, let $\mathrm{IH}(c,k)$ assert, simultaneously for every $n\geq c$, every parameter polytope $P$, and every naive coordinate-flag row germ $\mathcal E$ on an open subset $U\subseteq\R^n\times\DCone_k\times P$, that at every point $e_0=(x_0,\beta_0,u_0)\in U$ in a piece $A_0$ of relative spatial dimension $a=n-c$:
\begin{enumerate}[label=\textup{(\arabic*)}]
  \item $e_0$ is conical for $\mathcal E$ (\lk{definition.11.2.34}{Definition\nobreakspace 11.2.34\null });
  \item the across-row stratified PL product $H\colon F\times V\xrightarrow{\cong}\mathcal E|_W$ of~\lk{section*.1453}{\textup{{\textup  {(d)}}\null }} exists;
  \item if $\beta_0=0$, the homogeneous fibre refinement of~\lk{section*.1454}{\textup{{\textup  {(e)}}\null }} holds.
\end{enumerate}
We prove $\mathrm{IH}(c,k)$ by lexicographic induction on $(c,k)\in\Z_{\geq0}^2$ ($c$ first).
Once $\mathrm{IH}(c,k)$ is established for all $(c,k)$, transporting along the linear isomorphism $\DCone_k\cong\DCone_k^{\mathrm{cum}}$ (\lk{notation.13.2.21}{Notation\nobreakspace 13.2.21\null }, \lk{section*.1409}{Lemma\nobreakspace 13.4.12\null \nobreakspace\textup{{\textup  {(iii)}}\null }}) handles $X=\DCone_k^{\mathrm{cum}}$, while row-reduction coordinates on $\DSt{k}$ with product-only polytope absorption handle $X=\DSt{k}$, yielding $(U,\mathcal E)\in\PLStrat$ by \lk{corollary.11.5.7}{Corollary\nobreakspace 11.5.7\null } together with~\lk{section*.1453}{\textup{{\textup  {(d)}}\null }} and~\lk{section*.1454}{\textup{{\textup  {(e)}}\null }} (and row charts on row restrictions already hold by Step~0, giving~\lk{section*.1452}{\textup{{\textup  {(c)}}\null }}).

Fix $(c,k)\in\Z_{\geq0}^2$, assume $\mathrm{IH}(c',k')$ for all $(c',k')<_{\mathrm{lex}}(c,k)$, and let $n\geq c$, $P$ (of dimension $p$), $\mathcal E$ on $U\subseteq\R^n\times\DCone_k\times P$, and $e_0=(x_0,\beta_0,u_0)\in A_0$ of relative spatial dimension $a=n-c$ be given.

\emph{Case~3.1: positive rows ($\beta_0\in(\DCone_k)_j$, $1\leq j\leq k$).}
Transporting $\mathcal E$ by barycentric row-reduction coordinates at $\beta_0$ (\lk{section*.1396}{Construction\nobreakspace 13.4.6\null \nobreakspace\textup{{\textup  {(4)}}\null }}, \lk{section*.1409}{Lemma\nobreakspace 13.4.12\null \nobreakspace\textup{{\textup  {(iii)}}\null }}) produces a naive coordinate-flag row germ $\mathcal E'$ over $\DCone_{k-j}\times(P\times P_{\mathrm{row}})$ at a zero-row point of unchanged relative spatial dimension $a$ and codimension $c$.
Since $(c,k-j)<_{\mathrm{lex}}(c,k)$ and $P\times P_{\mathrm{row}}$ is a parameter polytope (\lk{lemma.13.4.7}{Lemma\nobreakspace 13.4.7\null }), $\mathrm{IH}(c,k-j)$ and the product-only polytope absorption above give~(1) and~(2) at $e_0$.

\emph{Case~3.2: zero row and codimension zero ($\beta_0=0$, $c=0$, so $a=n$, including $n=0$).}
Since $\mathcal E^{\leq n-1}$ is closed in $U$ and $e_0\notin\mathcal E^{\leq n-1}$, choose a convex product neighbourhood $W=V_x\times\{\beta\in\DCone_k:\norm{\beta}_1<\varepsilon\}\times V_P\subseteq U\setminus\mathcal E^{\leq n-1}$ of $e_0$ ($V_x\subseteq\R^n$ an open ball, $V_x=\{0\}$ if $n=0$; $V_P\subseteq P$ convex relatively open).
Every piece meeting $W$ has relative spatial dimension $n$, hence is open in its row (\lk{section*.1407}{Lemma\nobreakspace 13.4.12\null \nobreakspace\textup{{\textup  {(i)}}\null }}); since each row intersection $W_j$ is convex and connected, $\mathcal E|_W$ is the row partition of $W$.
Setting $\mathcal N=\{0\}\times\DCone_k\in\PLStrat$ (\lk{lemma.11.4.7}{Lemma\nobreakspace 11.4.7\null }, \lk{lemma.11.2.38}{Lemma\nobreakspace 11.2.38\null }, \lk{lemma.11.2.36}{Lemma\nobreakspace 11.2.36\null }), $F=\{0\}\times\{\norm{\beta}_1<\varepsilon\}\subseteq\mathcal N$, $V=V_x\times V_P$, and $H((0,\beta),(z,u))=(z,\beta,u)$, with $\sigma(0,\beta)=\beta$ and $\Gamma=0\in\R^0$, establishes~(1)--(3) at $e_0$.

\emph{Case~3.3: zero row and positive codimension ($\beta_0=0$, $c\geq1$, so $0\leq a=n-c<n$ and $n\geq1$).}
Form the graph $\Gamma$, open neighbourhood $W_\Gamma$, shear $\Theta$, shifted naive row germ $\widetilde{\mathcal E}=\Theta_*(\mathcal E|_{W_\Gamma})$, finite tangent fan $\mathcal F_{\mathrm{tan}}$, and homogeneous tangent partition $\mathcal E_{\mathrm{tan}}$ on $N\times Q=(\R^c\times\DCone_k)\times(\R^a\times T_{u_0}P)$ (\lk{construction.13.4.20}{Construction\nobreakspace 13.4.20\null }, \lk{lemma.13.4.21}{Lemma\nobreakspace 13.4.21\null }, \lk{section*.1428}{Lemma\nobreakspace 13.4.22\null \nobreakspace\textup{{\textup  {(i)}}\null }}).
By \lk{lemma.13.4.23}{Lemma\nobreakspace 13.4.23\null } and \lk{section*.1444}{Lemma\nobreakspace 13.4.36\null \nobreakspace\textup{{\textup  {(i)}}\null }}, the tangent data with $M=\DCone_k$, $h(\beta)=\norm{\beta}_1$, $\theta=\id_{\DCone_k}$ ($\theta=0$ if $k=0$), and $d(\sigma)=b(\sigma)-a$ satisfy \lk{hypothesis.13.4.25}{Hypothesis\nobreakspace 13.4.25\null }.
Form the box $D$, gauge $\rho$, and compact unit section $\Sigma=\rho^{-1}(1)$ of \lk{construction.13.4.26}{Construction\nobreakspace 13.4.26\null }.

Fix any noncentral point $(w^*,q^*)=(\tilde x^*,\beta^*,\tilde z^*,\tilde u^*)\in(N\times Q)\setminus(\{0\}\times Q)$, lying in a piece of $\mathcal E_{\mathrm{tan}}$ of relative spatial dimension $b_1\geq a$.
Let $\R^\ell$ be the ambient Euclidean space of $P$, and set $P_0=T_{u_0}P\cap(\tilde u^*+[-1,1]^\ell)$, a compact convex $p$-polytope whose relative interior $\operatorname{int}(P_0)$ in $T_{u_0}P$ contains $\tilde u^*$; by \lk{section*.1430}{Lemma\nobreakspace 13.4.22\null \nobreakspace\textup{{\textup  {(iii)}}\null }}, $\mathcal E_{\mathrm{loc}}=\mathcal E_{\mathrm{tan}}|_{N\times\R^a\times\operatorname{int}(P_0)}$ is a naive coordinate-flag row germ over $\DCone_k\times P_0$ with unchanged relative spatial dimensions.
We check that $(w^*,q^*)$ reduces to a strictly smaller lexicographic index:
\begin{itemize}
  \item if $\beta^*\in(\DCone_k)_j$ with $j\geq1$, barycentric row reduction at $\beta^*$ gives a zero-row point of codimension $c_1=n-b_1\leq c$ and directed degree $k-j<k$, so $(c_1,k-j)<_{\mathrm{lex}}(c,k)$;
  \item if $\beta^*=0$, then $\tilde x^*\neq0$; choose $\lambda>0$ with $\lambda(w^*,q^*)\in\ost(p_*)-p_*$, and put $(z_\lambda,u_\lambda)=(z_0,u_0)+\lambda q^*$.
    By \lk{section*.1422}{Construction\nobreakspace 13.4.20\null \nobreakspace\textup{{\textup  {(3)}}\null }},
    \[
      e_\lambda:=\Theta^{-1}\bigl(p_*+\lambda(w^*,q^*)\bigr)
      =\bigl(\Gamma(z_\lambda,u_\lambda)+\lambda\tilde x^*,\,z_\lambda,\,0,\,u_\lambda\bigr)\in W_\Gamma.
    \]
    Its first block differs from $\Gamma(z_\lambda,u_\lambda)$, so $e_\lambda\notin A_0$, and the piece of $\mathcal E$ through $e_\lambda$ has relative spatial dimension greater than $a$ (\lk{section*.1425}{Lemma\nobreakspace 13.4.21\null \nobreakspace\textup{{\textup  {(i)}}\null }}).
    This dimension is $b_1$, since $\Theta$, restriction to $\ost(p_*)$, and dilation preserve relative spatial dimensions (\lk{section*.1426}{Lemma\nobreakspace 13.4.21\null \nobreakspace\textup{{\textup  {(ii)}}\null }}, \lk{section*.1408}{Lemma\nobreakspace 13.4.12\null \nobreakspace\textup{{\textup  {(ii)}}\null }}, \lk{section*.1428}{Lemma\nobreakspace 13.4.22\null \nobreakspace\textup{{\textup  {(i)}}\null }}).
    Hence $c_1=n-b_1<c$ and $(c_1,k)<_{\mathrm{lex}}(c,k)$.
\end{itemize}
In both subcases, the induction hypothesis (with product-only polytope absorption when $\beta^*\neq0$) applies to $\mathcal E_{\mathrm{loc}}$ at $(w^*,q^*)$, proving that:
\begin{itemize}
  \item every point of $(N\times Q)\setminus(\{0\}\times Q)$ is conical for $\mathcal E_{\mathrm{tan}}$ (\lk{section*.1339}{Lemma\nobreakspace 11.5.6\null \nobreakspace\textup{{\textup  {(i)}}\null }});
  \item at every point $(w^*,q^*)\in\Sigma\times Q$, where $d_0=d_0(w^*,q^*)=b_1-a$ by \lk{section*.1445}{Lemma\nobreakspace 13.4.36\null \nobreakspace\textup{{\textup  {(ii)}}\null }}, there is a stratified PL product $H_1\colon F_1\times V_1\xrightarrow{\cong}\mathcal E_{\mathrm{loc}}|_{W_1}$ over $(\last_{b_1}(\tilde x,\tilde z),\tilde u)=(\last_{d_0}\tilde x,q)$ preserving $\beta$, verifying the fan chart hypothesis (\lk{definition.13.4.28}{Definition\nobreakspace 13.4.28\null }).
\end{itemize}
By \lk{lemma.13.4.35}{Lemma\nobreakspace 13.4.35\null } (which uses \lk{lemma.13.4.27}{Lemma\nobreakspace 13.4.27\null } solely to restrict the local products $H_1$ to $\rho=1$), there is an $\mathcal E_{\mathrm{tan}}$-preserving PL homeomorphism $\Psi\colon(N,\mathcal L_0)\times Q\xrightarrow{\cong}(N\times Q,\mathcal E_{\mathrm{tan}})$ over $Q$ fixing $\{0\}\times Q$ pointwise and preserving $\rho$ and $\beta$.
By \lk{section*.1447}{Lemma\nobreakspace 13.4.37\null \nobreakspace\textup{{\textup  {(i)}}\null }}, $(N,\mathcal N)=(N,\mathcal L_0)$ is a positively homogeneous triangulated partition with central piece $\{0\}$.
Near each of its points $q$, the convex cone $Q\subseteq\R^{a+\ell}$ agrees with the compact convex $(a+p)$-polytope $Q\cap(q+[-1,1]^{a+\ell})$, so $Q$ is a connected PL manifold with boundary of dimension $a+p=\dim(\{0\}\times Q)$ (\lk{lemma.11.2.40}{Lemma\nobreakspace 11.2.40\null }).
Because every point of $(N\times Q)\setminus(\{0\}\times Q)$ is conical, applying \lk{lemma.11.5.10}{Lemma\nobreakspace 11.5.10\null } at each point of $\{0\}\times Q$ to $(q,w)\mapsto\Psi(w,q)$ proves that every point of $\{0\}\times Q$ is conical too; hence $\mathcal E_{\mathrm{tan}}\in\PLStrat$ (\lk{corollary.11.5.7}{Corollary\nobreakspace 11.5.7\null }).
By \lk{section*.1448}{Lemma\nobreakspace 13.4.37\null \nobreakspace\textup{{\textup  {(ii)}}\null }}, $\mathcal N\in\PLStrat$ is a positively homogeneous coordinate-flag row germ on $\R^c\times\DCone_k$ over $\DCone_k\times\{\bullet\}$ with zero-row stratum $\{(0,0)\}$.
Choosing an open neighbourhood $F\subseteq\mathcal N$ of $(0,0)$ and a relatively open convex neighbourhood $\widetilde V\subseteq Q$ of $(0,0)$ such that $\Psi(F\times\widetilde V)\subseteq\ost(p_*)-p_*$ and $V=\widetilde V+(z_0,u_0)\subseteq V_\Gamma$, the map
\[
  H\colon F\times V\xrightarrow{\;\cong\;}\mathcal E|_W,
  \qquad
  H(w,z,u)=\Theta^{-1}\bigl(\Psi(w,z-z_0,u-u_0)+p_*\bigr),
\]
onto $W=\Theta^{-1}(\Psi(F\times\widetilde V)+p_*)\subseteq W_\Gamma$ is a stratified PL isomorphism satisfying~(1)--(3) at $e_0$ (\lk{section*.1428}{Lemma\nobreakspace 13.4.22\null \nobreakspace\textup{{\textup  {(i)}}\null }}, \lk{section*.1425}{Lemma\nobreakspace 13.4.21\null \nobreakspace\textup{{\textup  {(i)}}\null }}, \lk{lemma.11.2.36}{Lemma\nobreakspace 11.2.36\null }).
This completes the lexicographic induction and proves~\lk{section*.1450}{\textup{{\textup  {(a)}}\null }}$\;\Leftrightarrow\;$\lk{section*.1451}{\textup{{\textup  {(b)}}\null }}$\;\Leftrightarrow\;$\lk{section*.1452}{\textup{{\textup  {(c)}}\null }} together with~\lk{section*.1453}{\textup{{\textup  {(d)}}\null }}--\lk{section*.1454}{\textup{{\textup  {(e)}}\null }}.

\emph{Step~4: Assertion~\lk{section*.1455}{\textup{{\textup  {(f)}}\null }}.}
Under~\lk{section*.1450}{\textup{{\textup  {(a)}}\null }}--\lk{section*.1452}{\textup{{\textup  {(c)}}\null }}, Step~0 and \lk{section*.1401}{Lemma\nobreakspace 13.4.10\null \nobreakspace\textup{{\textup  {(i)}}\null }} show that the strata of relative spatial dimension at most $d$ are downward-closed in the frontier poset of $(U,\mathcal E)\in\PLStrat$, so \lk{lemma.11.2.41}{Lemma\nobreakspace 11.2.41\null } exhibits $\mathcal E^{\leq d}$ as a closed subpolyhedron of $U$ belonging to $\PLStrat$.
For any open $W\subseteq U$, \lk{section*.1408}{Lemma\nobreakspace 13.4.12\null \nobreakspace\textup{{\textup  {(ii)}}\null }} shows that $\mathcal E|_W$ is again a naive coordinate-flag row germ with $a(C)=a(A)$ on every connected component $C$ of $A\cap W$ and $(\mathcal E|_W)^{\leq d}=\mathcal E^{\leq d}\cap W$, so \lk{lemma.13.2.20}{Lemma\nobreakspace 13.2.20\null } gives rowwise piecewise open-skeleton submersion and~\lk{section*.1451}{\textup{{\textup  {(b)}}\null }} holds on $W$, whence the proved equivalence supplies~\lk{section*.1450}{\textup{{\textup  {(a)}}\null }}--\lk{section*.1454}{\textup{{\textup  {(e)}}\null }} on $W$.
\end{proof}

\begin{theorem}[Local products across directed rows]
\label{thm:flfam-across-row-tails}
Let $n,k\geq0$, let $P$ be a parameter polytope, let $X\in\{\DCone_k,\DCone_k^{\mathrm{cum}},\DSt{k}\}$, and let $s\colon\R^n\times X\times P\to X$ be the projection.
Let $\mathcal E$ be a coordinate-flag row germ on an open subset $U\subseteq\R^n\times X\times P$ (\lk{definition.13.4.5}{Definition\nobreakspace 13.4.5\null }), and let $e_0=(x_0,s_0,u_0)\in U$ lie in a stratum $A_0$ of relative spatial dimension $a\in[0,n]$.
\begin{enumerate}[label=\textup{(\roman*)}]
  \item\ilb{item:flfam-across-row-tails-product} There exist an open neighbourhood $W\subseteq U$ of $e_0$, a relatively open convex neighbourhood $V\subseteq\R^a\times P$ of $(\last_a x_0,u_0)$, an object $F\in\PLStrat$, a PL map $\sigma\colon F\to X$, and a stratified PL isomorphism
  \[
    H\colon F\times V\xrightarrow{\;\cong\;}\mathcal E|_W
  \]
  satisfying $(\last_a x,\pr_P)\circ H=\pr_V$ and $s\circ H=\sigma\circ\pr_F$.
  \item\ilb{item:flfam-across-row-tails-zero-row} If $X\in\{\DCone_k,\DCone_k^{\mathrm{cum}}\}$ and $s_0=0$, then $W$, $V$, $F$, $H$, and $\sigma$ in~\lk{section*.1457}{\textup{{\textup  {(i)}}\null }} can be chosen so that $F$ is an open neighbourhood of $(0,0)$ in a positively homogeneous coordinate-flag row germ $\mathcal N$ on $\R^{n-a}\times X$ over $X\times\{\bullet\}$ (\lk{definition.13.4.5}{Definition\nobreakspace 13.4.5\null }) with zero-row stratum $\{(0,0)\}$, $\sigma=\pr_X|_F$, and $H(0,0,z,u)=(\Gamma(z,u),z,0,u)$ for a PL map $\Gamma\colon V\to\R^{n-a}$ whose graph $\{(\Gamma(z,u),z,0,u):(z,u)\in V\}$ equals $A_0\cap W$.
\end{enumerate}
\end{theorem}
\begin{proof}[prf:flfam-across-row-tails]
Each row restriction has row charts by \lk{definition.13.4.5}{Definition\nobreakspace 13.4.5\null }, hence piecewise open-skeleton submersion by \lk{lemma.13.2.20}{Lemma\nobreakspace 13.2.20\null }.
The frontier condition follows from the conicality in \lk{definition.13.4.5}{Definition\nobreakspace 13.4.5\null } (\lk{proposition.11.2.31}{Proposition\nobreakspace 11.2.31\null }).
Apply \lk{theorem.13.4.38}{Theorem\nobreakspace 13.4.38\null } with $\Omega=\R^n$ to obtain the asserted products (\lk{section*.1453}{Theorem\nobreakspace 13.4.38\null \nobreakspace\textup{{\textup  {(d)}}\null }}, \lk{section*.1454}{Theorem\nobreakspace 13.4.38\null \nobreakspace\textup{{\textup  {(e)}}\null }}).
\end{proof}

\begin{theorem}[Naive row germs are conical]
\label{thm:flfam-naive-germs-conical}
Let $n,k\geq0$, let $P$ be a parameter polytope, and let $X\in\{\DCone_k,\DCone_k^{\mathrm{cum}},\DSt{k}\}$.
Every naive coordinate-flag row germ $\mathcal E$ on an open subset $U\subseteq\R^n\times X\times P$ (\lk{definition.13.4.11}{Definition\nobreakspace 13.4.11\null }) satisfies $(U,\mathcal E)\in\PLStrat$ and is a coordinate-flag row germ (\lk{definition.13.4.5}{Definition\nobreakspace 13.4.5\null }) with the same pieces and relative spatial dimensions.
\end{theorem}
\begin{proof}[prf:flfam-naive-germs-conical]
By \lk{definition.13.4.11}{Definition\nobreakspace 13.4.11\null }, the row restrictions have row charts and the relative skeleta are closed.
The row charts give piecewise open-skeleton submersion (\lk{lemma.13.2.20}{Lemma\nobreakspace 13.2.20\null }).
With $\Omega=\R^n$, \lk{theorem.13.4.38}{Theorem\nobreakspace 13.4.38\null } now gives $(U,\mathcal E)\in\PLStrat$ by \lk{section*.1451}{Theorem\nobreakspace 13.4.38\null \nobreakspace\textup{{\textup  {(b)}}\null }} and \lk{section*.1452}{Theorem\nobreakspace 13.4.38\null \nobreakspace\textup{{\textup  {(c)}}\null }}, so $\mathcal E$ is a coordinate-flag row germ by \lk{lemma.13.4.13}{Lemma\nobreakspace 13.4.13\null }.
\end{proof}

\begin{theorem}[Flagged-stratified partitions are conically-PL]
\label{thm:flfam-across-rows-frontier}
Let $n,k\geq0$, let $P$ be a parameter polytope, let $X\in\{\DCone_k,\DCone_k^{\mathrm{cum}},\DSt{k}\}$, let $\Omega\subseteq\R^n$ be an open box (\lk{notation.13.2.2}{Notation\nobreakspace 13.2.2\null }), and let $U\subseteq\Omega\times X\times P$ be open.
Let $\mathcal E$ be a row-refining triangulated partition of $U$ (\lk{notation.13.2.22}{Notation\nobreakspace 13.2.22\null }) that satisfies the frontier condition (\lk{definition.13.2.24}{Definition\nobreakspace 13.2.24\null }) and whose row restrictions $\mathcal E_j$ ($0\leq j\leq k$) satisfy piecewise open-skeleton submersion (\lk{definition.13.2.19}{Definition\nobreakspace 13.2.19\null }).
Then $(U,\mathcal E)\in\PLStrat$ and $\mathcal E$ is a coordinate-flag row germ (\lk{definition.13.4.5}{Definition\nobreakspace 13.4.5\null }).
In particular, every flagged-stratified partition (\lk{definition.13.2.25}{Definition\nobreakspace 13.2.25\null }) belongs to $\PLStrat$ and is a coordinate-flag row germ.
\end{theorem}
\begin{proof}[prf:flfam-across-rows-frontier]
The hypotheses are those of \lk{theorem.13.4.38}{Theorem\nobreakspace 13.4.38\null } together with its condition~\lk{section*.1450}{\textup{{\textup  {(a)}}\null }}, so \lk{section*.1452}{Theorem\nobreakspace 13.4.38\null \nobreakspace\textup{{\textup  {(c)}}\null }} gives conicality and the row charts.
A flagged-stratified partition is the case $X=\DSt{k}$ (\lk{definition.13.2.25}{Definition\nobreakspace 13.2.25\null }).
\end{proof}

The frontier condition across rows in \lk{theorem.13.4.41}{Theorem\nobreakspace 13.4.41\null } cannot be dropped, as the following example shows.

\begin{definition}[The vanishing vertex]
\label{def:flfam-vanishing-vertex}
Identify $\DSt{1}$ with $[0,1]\ni t$, with rows $\Row_0^1=\{0\}$ and $\Row_1^1=(0,1]$ (\lk{lemma.11.4.7}{Lemma\nobreakspace 11.4.7\null }).
The \emph{vanishing vertex} is the partition $\mathcal V$ of $\R\times\DSt{1}$ into the four subsets
\begin{equations*}[rL1rL]
  A_0&=\R\times\{0\}, &
  C&=\{(t,t):0<t\leq1\},\\
  H_-&=\{(x,t):t>0,\ x<t\}, &
  H_+&=\{(x,t):t>0,\ x>t\}.
\end{equations*}
\end{definition}

\begin{counterexample}[Rowwise flags do not imply conicality across rows]
\label{cex:flfam-across-rows-needs-frontier}
The vanishing vertex $\mathcal V$ (\lk{definition.13.4.42}{Definition\nobreakspace 13.4.42\null }) is a triangulated partition of $\R\times\DSt{1}$ invariant under translation in $x$ on $\{\pm x>2\}$.
Its restrictions to $\R\times\Row_0^1$ and to $\R\times\Row_1^1$ satisfy piecewise open-skeleton submersion (\lk{definition.13.2.19}{Definition\nobreakspace 13.2.19\null }).
However, $(0,0)\in A_0\cap\overline C$ while $A_0\not\subseteq\overline C$, so $\mathcal V$ violates the frontier condition (\lk{definition.13.2.24}{Definition\nobreakspace 13.2.24\null }) and does not belong to $\PLStrat$.
\end{counterexample}
\begin{proof}[prf:flfam-across-rows-needs-frontier]
The four pieces of $\mathcal V$ are nonempty and connected, and a triangulation of $\R\times[0,1]$ having $\{(t,t):0\leq t\leq1\}$ and $\R\times\{0\}$ as unions of edges is compatible with $\mathcal V$.
Because $C\subseteq[0,1]\times[0,1]$, $\mathcal V$ is invariant under translation in $x$ on $\{\pm x>2\}$.
In $\Row_0^1=\{0\}$, the sole piece is $A_0=\R\times\{0\}$ of relative spatial dimension $1$, trivialized by $\id$ over $\last_d$ for $d\in\{0,1\}$.
In $\Row_1^1=(0,1]$, $C$ has relative spatial dimension $0$ and $H_\pm$ have relative spatial dimension $1$, so $\mathcal V_{\Row_1^1}^{\geq1}=H_-\cup H_+$ is open; at $d=0$, the shear $(x,t)\mapsto(x+t,t)$ is a piecewise isomorphism from $(\R,\{(-\infty,0),\{0\},(0,\infty)\})\times(0,1]$ onto $\R\times(0,1]$ over $(0,1]$, and at $d=1$ each point of $H_\pm$ has an open neighbourhood in one piece.
Finally, $\overline C=\{(t,t):0\leq t\leq1\}$ meets $A_0$ only in $(0,0)$, violating the frontier condition, so $\mathcal V\notin\PLStrat$ by \lk{corollary.11.2.32}{Corollary\nobreakspace 11.2.32\null }.
\end{proof}

\begin{corollary}[Flagged-stratified partitions are the substratifications with row charts]
\label{cor:flfam-naive-families-agree}
Let $n,k\geq0$, let $P$ be a parameter polytope, put $B=\DSt{k}\times P$, let $\Omega\subseteq\R^n$ be an open box (\lk{notation.13.2.2}{Notation\nobreakspace 13.2.2\null }), and let $U\subseteq\Omega\times B$ be open.
For a partition $E$ of $U$ into nonempty connected subsets, the following two conditions are equivalent:
\begin{enumerate}[label=\textup{(\roman*)}]
  \item\ilb{item:flfam-naive-families-agree-naive} $E$ is a flagged-stratified partition of $U$ (\lk{definition.13.2.25}{Definition\nobreakspace 13.2.25\null });
  \item\ilb{item:flfam-naive-families-agree-flagged} $E$ is a substratification of $(\Omega\times B)|_U$ (\lk{definition.13.2.11}{Definition\nobreakspace 13.2.11\null }, \lk{lemma.11.2.36}{Lemma\nobreakspace 11.2.36\null }) and, for every row $S$ of $B$, the row restriction $E_S=E|_{U\cap(\Omega\times S)}$ admits a row chart at every point (\lk{definition.13.2.16}{Definition\nobreakspace 13.2.16\null }).
\end{enumerate}
When these hold, $(U,E)\in\PLStrat$ has the pieces of $E$ as strata.
\end{corollary}
\begin{proof}[prf:flfam-naive-families-agree]
\emph{Implication~\lk{section*.1463}{\textup{{\textup  {(i)}}\null }}$\;\Rightarrow\;$\lk{section*.1464}{\textup{{\textup  {(ii)}}\null }}.}
By \lk{theorem.13.4.41}{Theorem\nobreakspace 13.4.41\null }, $(U,E)\in\PLStrat$ with strata the pieces of $E$, and $E$ is a coordinate-flag row germ.
Its strata are connected and lie in single rows, hence in single strata of $(\Omega\times B)|_U$, and its order is the frontier order (\lk{corollary.11.2.32}{Corollary\nobreakspace 11.2.32\null }), so $E$ is a substratification (\lk{definition.13.2.11}{Definition\nobreakspace 13.2.11\null }).
The row charts are those of \lk{section*.1392}{Definition\nobreakspace 13.4.5\null \nobreakspace\textup{{\textup  {(i)}}\null }}.

\emph{Implication~\lk{section*.1464}{\textup{{\textup  {(ii)}}\null }}$\;\Rightarrow\;$\lk{section*.1463}{\textup{{\textup  {(i)}}\null }}.}
The partition $E\in\PLStrat$ is a triangulated partition whose pieces are its strata (\lk{lemma.11.5.3}{Lemma\nobreakspace 11.5.3\null }); they lie in single rows and satisfy the frontier condition (\lk{proposition.11.2.31}{Proposition\nobreakspace 11.2.31\null }).
For every row $S$, the row restriction $E_S\in\PLStrat$ (\lk{lemma.11.2.42}{Lemma\nobreakspace 11.2.42\null }) is a triangulated partition admitting a row chart at every point, so it satisfies piecewise open-skeleton submersion (\lk{section*.1374}{Lemma\nobreakspace 13.2.20\null \nobreakspace\textup{{\textup  {(ii)}}\null }}, \lk{section*.1373}{Lemma\nobreakspace 13.2.20\null \nobreakspace\textup{{\textup  {(i)}}\null }}).
Hence $E$ is flagged-stratified (\lk{definition.13.2.25}{Definition\nobreakspace 13.2.25\null }).
\end{proof}

\begin{lemma}[Flagged-stratified partitions over $\DSt{k}\times P$ coincide with coordinate-flag row germs]
\label{lem:flfam-flagged-germs}
Let $n,k\geq0$, let $P$ be a parameter polytope, and let $U\subseteq\R^n\times\DSt{k}\times P$ be open.
\begin{enumerate}[label=\textup{(\roman*)}]
  \item\ilb{item:flfam-flagged-germs-coincidence} A partition $\mathcal E$ of $U$ is a coordinate-flag row germ over $\DSt{k}\times P$ (\lk{definition.13.4.5}{Definition\nobreakspace 13.4.5\null }) if and only if it is a flagged-stratified partition of $U$ (\lk{definition.13.2.25}{Definition\nobreakspace 13.2.25\null }, with $\Omega=\R^n$).
  \item\ilb{item:flfam-flagged-germs-open-restriction} For every flagged-stratified family $E$ over $\DSt{k}\times P$, its restriction $E|_U$ is a coordinate-flag row germ.
\end{enumerate}
\end{lemma}
\begin{proof}[prf:flfam-flagged-germs]
\emph{Assertion~\lk{section*.1466}{\textup{{\textup  {(i)}}\null }}.}
If $\mathcal E$ is a coordinate-flag row germ on $U$, then $\mathcal E\in\PLStrat$ refines the rows of $\DSt{k}\times P$ with the frontier order (\lk{corollary.11.2.32}{Corollary\nobreakspace 11.2.32\null }), so it is a substratification of $(\R^n\times\DSt{k}\times P)|_U$ (\lk{definition.13.2.11}{Definition\nobreakspace 13.2.11\null }), and \lk{section*.1392}{Definition\nobreakspace 13.4.5\null \nobreakspace\textup{{\textup  {(i)}}\null }} supplies a row chart at every point of every row, making $\mathcal E$ flagged-stratified (\lk{corollary.13.4.44}{Corollary\nobreakspace 13.4.44\null }).
Conversely, if $\mathcal E$ is flagged-stratified, then by \lk{corollary.13.4.44}{Corollary\nobreakspace 13.4.44\null } it is a substratification of $(\R^n\times\DSt{k}\times P)|_U$, so $\mathcal E\in\PLStrat$ refines the rows, and on every row $S=\Row_j^k\times P$ the restriction $\mathcal E_S\in\PLStrat$ is a triangulated partition (\lk{lemma.11.5.3}{Lemma\nobreakspace 11.5.3\null }) admitting a row chart at every point.
By \lk{lemma.13.2.17}{Lemma\nobreakspace 13.2.17\null }, every stratum $A$ of $\mathcal E_S$ has relative spatial dimension $a=\dim A-j-\dim P\in[0,n]$ equal to the spatial dimension of every row chart at its points, and $(\last_a x,s,u)|_A$ is a local PL homeomorphism.
Hence $\mathcal E$ is a coordinate-flag row germ (\lk{definition.13.4.5}{Definition\nobreakspace 13.4.5\null }).

\emph{Assertion~\lk{section*.1467}{\textup{{\textup  {(ii)}}\null }}.}
By \lk{corollary.13.4.44}{Corollary\nobreakspace 13.4.44\null } and \lk{lemma.11.2.36}{Lemma\nobreakspace 11.2.36\null }, $E|_U\in\PLStrat$ is a substratification of $(\R^n\times\DSt{k}\times P)|_U$.
For every row $S=\Row_j^k\times P$ and every point $e\in U\cap(\R^n\times S)$, let $\varphi\colon V\times\Cone(L)\xrightarrow{\cong}O$ be a row chart of $E_S$ at $e$ (\lk{corollary.13.4.44}{Corollary\nobreakspace 13.4.44\null }).
Since $L$ is compact, $\varphi^{-1}(O\cap U)$ contains $V'\times\Cone_{<\varepsilon}(L)$ for a connected relatively open neighbourhood $V'\subseteq V$ of $\pr_V(\varphi^{-1}(e))$ and some $\varepsilon>0$ (taking $\Cone_{<\varepsilon}(\varnothing)=\{0\}$ when $L=\varnothing$).
Restricting $\varphi$ to $V'\times\Cone_{<\varepsilon}(L)$ and re-expanding $\Cone_{<\varepsilon}(L)\simeq_{\PL}\Cone(L)$ (\lk{lemma.11.2.24}{Lemma\nobreakspace 11.2.24\null }\lk{section*.1283}{\textup{{\textup  {(i)}}\null }},\lk{section*.1284}{\textup{{\textup  {(ii)}}\null }}) yields a row chart of $(E|_U)_S$ at $e$.
Thus $E|_U$ is flagged-stratified on $U$ (\lk{corollary.13.4.44}{Corollary\nobreakspace 13.4.44\null }), hence a coordinate-flag row germ by~\lk{section*.1466}{\textup{{\textup  {(i)}}\null }}.
\end{proof}

\begin{lemma}[Closed skeleta]
\label{lem:flfam-closed-skeleta}
Let $n,k\geq0$, let $-1\leq d\leq n$, let $P$ be a parameter polytope (\lk{definition.11.2.39}{Definition\nobreakspace 11.2.39\null }), and let $X\in\{\DCone_k,\DCone_k^{\mathrm{cum}},\DSt{k}\}$.
For every coordinate-flag row germ $\mathcal E$ on an open subset $U\subseteq\R^n\times X\times P$ (\lk{definition.13.4.5}{Definition\nobreakspace 13.4.5\null }), the relative $d$-skeleton $\mathcal E^{\leq d}$ (\lk{notation.13.2.14}{Notation\nobreakspace 13.2.14\null }) is a closed subpolyhedron of $U$ belonging to $\PLStrat$.
In particular, for every flagged-stratified family $E$ over $B=\DSt{k}\times P$ (\lk{definition.13.2.25}{Definition\nobreakspace 13.2.25\null }), $E^{\leq d}$ is a closed subpolyhedron of $\R^n\times B$ belonging to $\PLStrat$, and for every row $S$ of $B$, the subset $E_S^{\leq d}=E^{\leq d}\cap(\R^n\times S)$ is closed in $\R^n\times S$.
\end{lemma}
\begin{proof}[prf:flfam-closed-skeleta]
We have $\mathcal E^{\leq-1}=\varnothing$, and for $n=0$, $\mathcal E^{\leq0}=U$; assume $n\geq1$ and $0\leq d\leq n$.
By \lk{section*.1401}{Lemma\nobreakspace 13.4.10\null \nobreakspace\textup{{\textup  {(i)}}\null }}, applicable by \lk{lemma.13.4.13}{Lemma\nobreakspace 13.4.13\null } and \lk{section*.1407}{Lemma\nobreakspace 13.4.12\null \nobreakspace\textup{{\textup  {(i)}}\null }}, the strata of $\mathcal E$ of relative spatial dimension at most $d$ are downward-closed in the frontier poset of $\mathcal E$.
Hence $\mathcal E^{\leq d}$ is a closed subpolyhedron of $U$ belonging to $\PLStrat$ by \lk{lemma.11.2.41}{Lemma\nobreakspace 11.2.41\null }.
For a flagged-stratified family $E$ over $B=\DSt{k}\times P$, \lk{lemma.13.4.45}{Lemma\nobreakspace 13.4.45\null } places $E$ in the previous case with $U=\R^n\times B$, and intersecting with $\R^n\times S$ gives closedness of $E_S^{\leq d}$ in $\R^n\times S$.
\end{proof}

\begin{lemma}[Fibrewise dimension equals relative spatial dimension]
\label{lem:flfam-fibre-dimension}
Assume \lk{hypothesis.13.2.12}{Hypothesis\nobreakspace 13.2.12\null } and that $E$ is flagged-stratified (\lk{definition.13.2.25}{Definition\nobreakspace 13.2.25\null }).
For every row $S$ of $B$, every stratum $A$ of $E_S$ of relative spatial dimension $a$, and every $b\in S$, every connected component of $A\cap(\Omega\times\{b\})$ is a PL $a$-manifold without boundary, hence has dimension $a$.
\end{lemma}
\begin{proof}[prf:flfam-fibre-dimension]
Let $(x,b)\in A\cap(\Omega\times\{b\})$, and let $\varphi\colon V\times\Cone(L)\xrightarrow{\cong}W$ be a row chart of $E_S$ at $(x,b)$ (\lk{corollary.13.4.44}{Corollary\nobreakspace 13.4.44\null }), whose spatial dimension is $a$ by \lk{lemma.13.2.17}{Lemma\nobreakspace 13.2.17\null } and \lk{lemma.11.5.3}{Lemma\nobreakspace 11.5.3\null }.
Substituting $\bullet\mapsto b$ into $\varphi$ via \lk{lemma.11.2.45}{Lemma\nobreakspace 11.2.45\null } and restricting to the connected component $V_b$ of $\{z\in\R^a:(z,b)\in V\}$ containing $\last_a x$ shows that $A\cap W\cap(\Omega\times\{b\})$ is locally PL homeomorphic to the open set $V_b\subseteq\R^a$ around $(x,b)$.
Hence every connected component of $A\cap(\Omega\times\{b\})$ is a PL $a$-manifold without boundary and has dimension $a$.
\end{proof}

\begin{proposition}[Three criteria for being flagged-stratified]
\label{prop:flfam-flagged-criteria}
Assume \lk{hypothesis.13.2.12}{Hypothesis\nobreakspace 13.2.12\null } with $n\geq1$, and write $\Omega=\prod_{i=1}^n I_i$.
The following three conditions are equivalent:
\begin{enumerate}[label=\textup{(\roman*)}]
  \item\ilb{item:flfam-flag-equivalences-open-skeleton-submersion} $E$ satisfies open-skeleton submersion (\lk{definition.13.2.18}{Definition\nobreakspace 13.2.18\null });
  \item\ilb{item:flfam-flag-equivalences-existence-row-charts} $E$ is flagged-stratified (\lk{definition.13.2.25}{Definition\nobreakspace 13.2.25\null });
  \item\ilb{item:flfam-flag-equivalences-rowwise-triviality-lower-dimensional-recursion} for every row $S$ of $B$, the projection $\pr_B\colon E_S\to S$ is locally stratified PL trivial, and, when $n\geq2$, $E_S^{\geq1}$, regarded as a substratification of an open subset of $\prod_{i<n}I_i\times(I_n\times S)$ over the open row base $T=I_n\times S$, satisfies the open-skeleton condition of \lk{definition.13.2.18}{Definition\nobreakspace 13.2.18\null }, measured relative to $T$ and with $n-1$ spatial coordinates; when $n=1$, $(\pr_1,\pr_B)\colon E_S^{\geq1}\to I_1\times S$ is locally stratified PL trivial.
\end{enumerate}
In the recursive condition put $E'=E_S^{\geq1}$ and $\Omega'=\prod_{i<n}I_i$.
Require $E'^{\geq0}=E'$ and, for each $0\leq e\leq n-1$, that $E'^{\geq e}$ be open in $E'$ and that
\[
 (\last_e^{\R^{n-1}},(\pr_n,\pr_B))\colon E'^{\geq e}\longrightarrow\last_e(\Omega')\times T
\]
have local stratified PL products over connected relatively open subsets of the target, with fibres in $\plStrat$.
\end{proposition}
\begin{proof}[prf:flfam-flagged-criteria]
\emph{Step~1: \lk{section*.1471}{\textup{{\textup  {(i)}}\null }} is equivalent to \lk{section*.1472}{\textup{{\textup  {(ii)}}\null }}.}
Fix a row $S=B_j$, a connected PL manifold with boundary (\lk{lemma.11.4.7}{Lemma\nobreakspace 11.4.7\null }, \lk{lemma.11.2.40}{Lemma\nobreakspace 11.2.40\null }).
The row restriction $E_S\in\PLStrat$ is a triangulated partition of $U\cap(\Omega\times S)$ whose pieces are its strata (\lk{lemma.11.5.3}{Lemma\nobreakspace 11.5.3\null }).
For $E_S$, condition~\lk{section*.1471}{\textup{{\textup  {(i)}}\null }} at $S$ is condition~\lk{section*.1375}{\textup{{\textup  {(iii)}}\null }} of \lk{lemma.13.2.20}{Lemma\nobreakspace 13.2.20\null }, which is equivalent to a row chart of $E_S$ at every point (\lk{section*.1374}{Lemma\nobreakspace 13.2.20\null \nobreakspace\textup{{\textup  {(ii)}}\null }}).
By \lk{corollary.13.4.44}{Corollary\nobreakspace 13.4.44\null }, these row charts on every row restriction of the substratification $E$ say exactly that $E$ is flagged-stratified.

\emph{Step~2: \lk{section*.1471}{\textup{{\textup  {(i)}}\null }} is equivalent to \lk{section*.1473}{\textup{{\textup  {(iii)}}\null }}.}
For $n\geq2$, $\dim T=\dim S+1$ gives $E'^{\geq e}=E_S^{\geq e+1}$, and on this locus
\[
 (\last_e^{\R^{n-1}},(\pr_n,\pr_B))=(\last_{e+1},\pr_B).
\]
For $n=1$ the only positive-degree condition is local triviality of $(\pr_1,\pr_B)$ on $E_S^{\geq1}$.
Hence~\lk{section*.1471}{\textup{{\textup  {(i)}}\null }} implies~\lk{section*.1473}{\textup{{\textup  {(iii)}}\null }}.
Conversely, under~\lk{section*.1473}{\textup{{\textup  {(iii)}}\null }}, restrict a local trivialization $\varphi_0\colon V_0\times F_0\xrightarrow{\cong}E_S|_{O_0}$ over $V_0\subseteq S$ to an open ball $U_0\subseteq\operatorname{int}(V_0)$.
Then $F_0\in\PLStrat$ (\lk{lemma.11.3.9}{Lemma\nobreakspace 11.3.9\null }).
Every stratum $A$ of $E_S$ meeting $O_0$ contains $\varphi_0(V_0\times T_0)$ for a stratum $T_0$ of $F_0$, so $\dim A=\dim S+\dim T_0\geq\dim S$.
Hence $E_S^{\geq0}=E_S$.
Every stratum $A$ of $E_S\setminus E_S^{\geq1}$ has minimal dimension $\dim A=\dim S$, so no other stratum lies in $\overline{A}$ (\lk{section*.1297}{Proposition\nobreakspace 11.2.31\null \nobreakspace\textup{{\textup  {(ii)}}\null }}); thus $E_S\setminus E_S^{\geq1}$ is downward closed in the frontier poset of $E_S$, hence closed in $E_S$ (\lk{lemma.11.2.41}{Lemma\nobreakspace 11.2.41\null }), and $E_S^{\geq1}$ is open in $E_S$.
The positive-degree conditions follow from the identities above, since a subset of $E_S^{\geq1}$ that is open there is open in $E_S$.
\end{proof}

\section{Moves on flagged families}
\label{sec:flfam-moves}

\begin{convention}[PL coordinate formulas]
\label{conv:flfam-coordinate-calculus}
In the following coordinate formulas we use composition (\lk{section*.1241}{Lemma\nobreakspace 11.1.13\null \nobreakspace\textup{{\textup  {(ii)}}\null }}), restriction to polyhedral subsets (\lk{lemma.11.1.24}{Lemma\nobreakspace 11.1.24\null }), and gluing on finite covers by closed subpolyhedra (\lk{section*.1266}{Lemma\nobreakspace 11.1.38\null \nobreakspace\textup{{\textup  {(ii)}}\null }}).
Finite minima and maxima are glued from their branches on the closed subpolyhedra where each branch is extremal.
For $a\leq b$, the interval clamp is $x\mapsto\operatorname{med}(a,x,b)$.
Clamping a coordinate between moving endpoints is the piecewise-linear version of the interval contraction used in these moves.
\end{convention}

\subsection{Flag transport and trailing maps}

\begin{definition}[Flag-compatible PL homeomorphisms]
\label{def:flfam-flag-compatible}
Let $n\geq1$, let $B$ be a polyhedron, let $\Omega,\Omega'\subseteq\R^n$ be open boxes (\lk{notation.13.2.2}{Notation\nobreakspace 13.2.2\null }), and let $U\subseteq\Omega\times B$ be open.
A PL homeomorphism $\Phi\colon\Omega'\times B\xrightarrow{\cong}U$ over $B$ is \emph{flag-compatible} if for every $1\leq d\leq n$ there is a PL homeomorphism $\Phi^{(d)}\colon\last_d(\Omega')\times B\xrightarrow{\cong}(\last_d\times\id_B)(U)$ onto an open subset of $\last_d(\Omega)\times B$ satisfying $(\last_d\times\id_B)\circ\Phi=\Phi^{(d)}\circ(\last_d\times\id_B)$ (\lk{notation.13.2.1}{Notation\nobreakspace 13.2.1\null }); we set $\Phi^{(0)}=\id_B$.
\end{definition}

\begin{proposition}[Flag-compatible homeomorphisms preserve and reflect flagged stratifications]
\label{prop:flfam-flag-transport}
Assume \lk{hypothesis.13.2.12}{Hypothesis\nobreakspace 13.2.12\null } with $n\geq1$, let $\Omega'\subseteq\R^n$ be an open box, and let $\Phi\colon\Omega'\times B\xrightarrow{\cong}U$ be a flag-compatible PL homeomorphism over $B$ (\lk{definition.13.5.2}{Definition\nobreakspace 13.5.2\null }).
Then $\Phi^*E=\{\Phi^{-1}(A):A\in E\}$ (\lk{definition.13.2.9}{Definition\nobreakspace 13.2.9\null }) is a substratification of $\Omega'\times B$ with identical rows and relative spatial dimensions, and $\Phi^*E$ is flagged-stratified if and only if $E$ is flagged-stratified (\lk{definition.13.2.25}{Definition\nobreakspace 13.2.25\null }).
\end{proposition}
\begin{proof}[prf:flfam-flag-transport]
Because $\Phi$ is a PL homeomorphism over $B$, $\Phi^*E\in\PLStrat$ (\lk{definition.11.2.26}{Definition\nobreakspace 11.2.26\null }) is a substratification of $\Omega'\times B$ with identical rows and relative spatial dimensions.
Assume $E$ is flagged-stratified, fix a row $S$ of $B$, a stratum $A\in E_S$, and $e'\in\Phi^{-1}(A)$, and let $\varphi\colon V\times\Cone(L)\xrightarrow{\cong}W$ be a row chart of $E_S$ at $\Phi(e')$ of spatial dimension $a$ (\lk{definition.13.2.16}{Definition\nobreakspace 13.2.16\null }, \lk{corollary.13.4.44}{Corollary\nobreakspace 13.4.44\null }).
Put $V'=(\Phi^{(a)}|_S)^{-1}(V)$, which is connected and relatively open in $\last_a(\Omega')\times S$ because $\Phi^{(a)}|_S$ is a PL homeomorphism onto an open subset of $\last_a(\Omega)\times S$ (\lk{definition.13.5.2}{Definition\nobreakspace 13.5.2\null }).
Then
\[
  \varphi':=\Phi^{-1}\circ\varphi\circ\bigl((\Phi^{(a)}|_S)\times\id_{\Cone(L)}\bigr)\colon V'\times\Cone(L)\xrightarrow{\;\cong\;}\Phi^{-1}(W)
\]
is a PL homeomorphism matching product strata with $(\Phi^*E)_S|_{\Phi^{-1}(W)}$, sending $V'\times\{0\}$ onto $\Phi^{-1}(A\cap W)=\Phi^{-1}(A)\cap\Phi^{-1}(W)$, and satisfying $(\last_a,\pr_S)\circ\varphi'=(\Phi^{(a)}|_S)^{-1}\circ(\last_a,\pr_S)\circ\varphi\circ((\Phi^{(a)}|_S)\times\id)=\pr_{V'}$ by flag compatibility.
Hence $\varphi'$ is a row chart of $(\Phi^*E)_S$ at $e'$, so $\Phi^*E$ is flagged-stratified (\lk{corollary.13.4.44}{Corollary\nobreakspace 13.4.44\null }).
Conversely, assume $\Phi^*E$ is flagged-stratified, and let $\varphi'\colon V'\times\Cone(L)\xrightarrow{\cong}W'$ be a row chart of $(\Phi^*E)_S$ of spatial dimension $a$ at a point $e'$.
Put $D=\Phi^{(a)}|_S$, so that $D(V')$ is connected and relatively open in $\last_a(\Omega)\times S$.
By flag compatibility, $\Phi\circ\varphi'\circ(D^{-1}\times\id_{\Cone(L)})\colon D(V')\times\Cone(L)\xrightarrow{\cong}\Phi(W')$ is a row chart of $E_S$ at $\Phi(e')$.
Hence $E$ is flagged-stratified (\lk{corollary.13.4.44}{Corollary\nobreakspace 13.4.44\null }).
\end{proof}

\begin{lemma}[PL flag isomorphisms and interval products are flag-compatible]
\label{lem:flfam-flag-compatible-examples}
Let $n\geq1$, let $B$ be a polyhedron, and let $\Omega=\prod_{i=1}^n I_i$ and $\Omega'=\prod_{i=1}^n I'_i$ be open boxes in $\R^n$ (\lk{notation.13.2.2}{Notation\nobreakspace 13.2.2\null }).
\begin{enumerate}[label=\textup{(\roman*)}]
  \item\ilb{item:flfam-flag-compatible-examples-flag-iso} Every PL flag isomorphism $\Phi\colon\R^n\times B\to\Omega\times B$ over $B$ with image $U$ (\lk{definition.13.2.3}{Definition\nobreakspace 13.2.3\null }) is a flag-compatible PL homeomorphism $\R^n\times B\xrightarrow{\cong}U$ (\lk{definition.13.5.2}{Definition\nobreakspace 13.5.2\null }).
  \item\ilb{item:flfam-flag-compatible-examples-interval-product} For PL homeomorphisms $h_i\colon I'_i\xrightarrow{\cong}I_i$ ($1\leq i\leq n$), the product $\Phi=h_1\times\cdots\times h_n\times\id_B\colon\Omega'\times B\xrightarrow{\cong}\Omega\times B$ is flag-compatible.
\end{enumerate}
\end{lemma}
\begin{proof}[prf:flfam-flag-compatible-examples]
\emph{Assertion~\lk{section*.1476}{\textup{{\textup  {(i)}}\null }}.}
By \lk{lemma.13.2.7}{Lemma\nobreakspace 13.2.7\null }, $U$ is open in $\Omega\times B$, $\Phi\colon\R^n\times B\xrightarrow{\cong}U$ is a PL homeomorphism, and for every $1\leq d\leq n$ its suffix $\Phi^{(d)}\colon\R^d\times B\xrightarrow{\cong}(\last_d\times\id_B)(U)$ is a PL flag isomorphism onto an open subset of $\last_d(\Omega)\times B$, with $\Phi^{(0)}=\id_B$.

\emph{Assertion~\lk{section*.1477}{\textup{{\textup  {(ii)}}\null }}.}
The product $\Phi=h_1\times\cdots\times h_n\times\id_B$ commutes with $\last_d\times\id_B$ via the PL homeomorphism $\Phi^{(d)}=h_{n-d+1}\times\cdots\times h_n\times\id_B$ for $1\leq d\leq n$, and via $\Phi^{(0)}=\id_B$.
\end{proof}

\begin{definition}[Trailing maps]
\label{def:flfam-trailing-map}
Let $n,n',k,k'\geq0$, let $P,P'$ be parameter polytopes, let $X\in\{\DCone_k,\DCone_k^{\mathrm{cum}},\DSt{k}\}$ and $X'\in\{\DCone_{k'},\DCone_{k'}^{\mathrm{cum}},\DSt{k'}\}$, and let $\mathcal E$ be a coordinate-flag row germ on an open subset $U\subseteq\R^n\times X\times P$ (\lk{definition.13.4.5}{Definition\nobreakspace 13.4.5\null }).
Let $U'\subseteq\R^{n'}\times X'\times P'$ be open and let $\psi\colon U'\to U$ be a PL map.
Let $e'_0=(x'_0,s'_0,u'_0)\in U'$ with $s'_0\in X'_{j'}$, suppose $e_0=\psi(e'_0)=(x_0,s_0,u_0)$ lies in a row-$j$ stratum $A_0$ of $\mathcal E$ of relative spatial dimension $a$, and set $c=n-a$ and $a'=n'-c$.
Assume $c\leq n'$ and $k'-j'=k-j$.
If $X=\DCone_k$, first replace all coordinates $\beta$ by the cumulative coordinates $\alpha_i=\sum_{h\geq i}\beta_h$ of \lk{notation.13.2.21}{Notation\nobreakspace 13.2.21\null }; do the same for $X'=\DCone_{k'}$.
Pass to cumulative row-reduction coordinates $(\xi'_{\mathrm{row}},\nu)\in P'_{\mathrm{row}}\times\DCone_{k-j}^{\mathrm{cum}}$ at $s'_0$ and $(\xi_{\mathrm{row}},\nu)\in P_{\mathrm{row}}\times\DCone_{k-j}^{\mathrm{cum}}$ at $s_0$ (\lk{construction.13.4.6}{Construction\nobreakspace 13.4.6\null }, \lk{lemma.13.4.7}{Lemma\nobreakspace 13.4.7\null }), and write $x'=(x'_{\leq c},z')$ with $z'=\last_{a'}x'$.
The map $\psi$ is \emph{trailing for $\mathcal E$ at $e'_0$} if, on an open neighbourhood of $e'_0$, there exists a PL map $(\psi_{\mathrm{sp}},\psi_{\mathrm{row}},\psi_{\mathrm{par}})$ into $\R^a\times P_{\mathrm{row}}\times P$ such that
\[
  \psi\bigl(x'_{\leq c},\,z',\,(\xi'_{\mathrm{row}},\nu),\,u'\bigr)
  =\bigl(x'_{\leq c},\;\psi_{\mathrm{sp}}(z',u',\xi'_{\mathrm{row}}),\;\bigl(\psi_{\mathrm{row}}(z',u',\xi'_{\mathrm{row}}),\,\nu\bigr),\;\psi_{\mathrm{par}}(z',u',\xi'_{\mathrm{row}})\bigr).
\]
The map $\psi$ is \emph{trailing for $\mathcal E$} if it is trailing for $\mathcal E$ at every point of $U'$.
\end{definition}

\begin{lemma}[Recognizing trailing maps by coordinate dependence]
\label{lem:flfam-trailing-dependency-criterion}
Use the setting of \lk{definition.13.5.5}{Definition\nobreakspace 13.5.5\null } at $e'_0$, with $c\leq n'$ and $k'-j'=k-j$. Work in cumulative row-reduction coordinates near $e'_0$ and $\psi(e'_0)$, and suppose $\psi$ preserves $\nu$.
\begin{enumerate}[label=\textup{(\roman*)}]
  \item\ilb{item:flfam-trailing-dependency-coordinates}
    Suppose locally that $\psi$ preserves the first $c$ spatial coordinates and that its remaining spatial outputs, output row coordinate, and output parameter depend only on $((x'_i)_{i\in I},\xi'_{\mathrm{row}},u')$ for some $I\subseteq\{c+1,\ldots,n'\}$. Then $\psi$ is trailing for $\mathcal E$ at $e'_0$.
  \item\ilb{item:flfam-trailing-dependency-unchanged-coordinates}
    Suppose $n'=n$ and, locally, $\psi$ fixes $x'_i$ for every $i$ outside some $I\subseteq\{c+1,\ldots,n\}$. If the spatial outputs indexed by $I$, the output row coordinate, and the output parameter depend only on $((x'_i)_{i\in I},\xi'_{\mathrm{row}},u')$, then $\psi$ is trailing for $\mathcal E$ at $e'_0$.
\end{enumerate}
\end{lemma}
\begin{proof}[prf:flfam-trailing-dependency-criterion]
For~\lk{section*.1479}{\textup{{\textup  {(i)}}\null }}, shrink to a product neighbourhood in the row-reduction coordinates (\lk{lemma.13.4.7}{Lemma\nobreakspace 13.4.7\null }). Fixing $x'_{\leq c}$ and $\nu$ at their values at $e'_0$ expresses the indicated outputs as a PL map of $(\last_{a'}x',\xi'_{\mathrm{row}},u')$. By the stated dependence, this map gives the same outputs everywhere in the neighbourhood. The leading coordinates and $\nu$ are preserved, giving the form of \lk{definition.13.5.5}{Definition\nobreakspace 13.5.5\null }.
For~\lk{section*.1480}{\textup{{\textup  {(ii)}}\null }}, the first $c$ coordinates are outside $I$, and every unchanged trailing coordinate is itself a projection of $\last_{a'}x'$. The same argument now applies with the full set of trailing spatial coordinates.
\end{proof}

\begin{lemma}[Controlled product substitution]
\label{lem:flfam-controlled-substitution-proto}
\begin{enumerate}[label=\textup{(\roman*)}]
  \item\ilb{item:flfam-controlled-substitution-general}
    Let $N,C,V,V'$ be polyhedra with $V$ and $V'$ connected, let $(F,\mathcal F)$ be a partitioned polyhedron with connected pieces, let $\sigma\colon F\to C$ be a PL map, let $W\subseteq N\times C\times V$ be open, and let
    \[
      H\colon(F,\mathcal F)\times V\xrightarrow{\;\cong\;}(W,\mathcal E),
      \qquad
      H(f,v)=\bigl(h(f,v),\,\sigma(f),\,v\bigr),
    \]
    be a piece-preserving PL isomorphism (with $V$ given its single-piece partition).
    For a PL map $\gamma\colon V'\to V$, define $\psi\colon N\times C\times V'\to N\times C\times V$ by $\psi(y,\nu,v')=(y,\nu,\gamma(v'))$ and set $W'=\psi^{-1}(W)$.
    Then
    \[
      H_\gamma\colon(F,\mathcal F)\times V'\xrightarrow{\;\cong\;}(W',\psi^*\mathcal E),
      \qquad
      H_\gamma(f,v')=\bigl(h(f,\gamma(v')),\,\sigma(f),\,v'\bigr),
    \]
    is a piece-preserving PL isomorphism with inverse $(y,\nu,v')\mapsto(\pr_F H^{-1}(y,\nu,\gamma(v')),v')$.
    If additionally $(F,\mathcal F)\in\PLStrat$ and $V'$ is a connected PL manifold with boundary, then $(W',\psi^*\mathcal E)\in\PLStrat$ and $H_\gamma$ is a stratified PL isomorphism.
  \item\ilb{item:flfam-controlled-substitution-trailing}
    Let $\mathcal E$ be a coordinate-flag row germ on an open $U\subseteq\R^n\times X\times P$ and let $\psi\colon U'\to U$ be a PL map trailing for $\mathcal E$ at $e'_0=(x'_0,s'_0,u'_0)\in U'$ (\lk{definition.13.5.5}{Definition\nobreakspace 13.5.5\null }), with $c=n-a\leq n'$ and $a'=n'-c=a+n'-n$.
    Then~\lk{section*.1482}{\textup{{\textup  {(i)}}\null }} applied in cumulative row-reduction coordinates to the across-row product of \lk{section*.1453}{Theorem\nobreakspace 13.4.38\null \nobreakspace\textup{{\textup  {(d)}}\null }}--\lk{section*.1454}{Theorem\nobreakspace 13.4.38\null \nobreakspace\textup{{\textup  {(e)}}\null }} yields both the local stratified PL product across rows over $(\last_{a'}x',u')$ and the row chart at $e'_0$ of spatial dimension $a'$ of \lk{lemma.13.5.8}{Lemma\nobreakspace 13.5.8\null }.
\end{enumerate}
\end{lemma}
\begin{proof}[prf:flfam-controlled-substitution-proto]
\emph{Assertion~\lk{section*.1482}{\textup{{\textup  {(i)}}\null }}.}
If $V'=\varnothing$, both sides are empty and have no pieces; assume $V'\neq\varnothing$.
Both $H_\gamma$ and $G(y,\nu,v'):=(\pr_F H^{-1}(y,\nu,\gamma(v')),v')$ are PL for the induced PL structures on open subsets (\lk{definition.11.1.16}{Definition\nobreakspace 11.1.16\null }, \lk{section*.1241}{Lemma\nobreakspace 11.1.13\null \nobreakspace\textup{{\textup  {(ii)}}\null }}, \lk{lemma.11.1.23}{Lemma\nobreakspace 11.1.23\null }, \lk{lemma.11.1.24}{Lemma\nobreakspace 11.1.24\null }).
Because $H(f,v)=(h(f,v),\sigma(f),v)$ preserves the last two coordinates, $\psi(H_\gamma(f,v'))=H(f,\gamma(v'))\in W$, so $H_\gamma$ maps into $W'$, and
\[
  G\bigl(H_\gamma(f,v')\bigr)=\bigl(\pr_F H^{-1}(H(f,\gamma(v'))),\,v'\bigr)=(f,v'),
\]
while for $(y,\nu,v')\in W'$ writing $H^{-1}(y,\nu,\gamma(v'))=(f,\gamma(v'))$ gives $h(f,\gamma(v'))=y$ and $\sigma(f)=\nu$, whence $H_\gamma(G(y,\nu,v'))=(y,\nu,v')$.
For every piece $T\in\mathcal F$,
\[
  \psi^{-1}\bigl(H(T\times V)\bigr)=H_\gamma(T\times V')
\]
is nonempty and connected because $T$ and $V'$ are, so the sets $H_\gamma(T\times V')$ are the pieces of the component pullback $\psi^*\mathcal E$ (\lk{definition.13.2.9}{Definition\nobreakspace 13.2.9\null }).
When $(F,\mathcal F)\in\PLStrat$ and $V'$ is a connected PL manifold with boundary, $F\times V'\in\PLStrat$ (\lk{lemma.11.2.37}{Lemma\nobreakspace 11.2.37\null }), making $(W',\psi^*\mathcal E)\in\PLStrat$ and $H_\gamma$ stratified.

\emph{Assertion~\lk{section*.1483}{\textup{{\textup  {(ii)}}\null }}.}
Pass to the cumulative row-reduction coordinates of \lk{definition.13.5.5}{Definition\nobreakspace 13.5.5\null } at $s'_0\in X'_{j'}$ and $s_0\in X_j$ (\lk{construction.13.4.6}{Construction\nobreakspace 13.4.6\null }, \lk{lemma.13.4.7}{Lemma\nobreakspace 13.4.7\null }), and put $C=\DCone_{k-j}^{\mathrm{cum}}$.
The target germ becomes a coordinate-flag row germ $\mathcal E'$ over $C\times(P\times P_{\mathrm{row}})$, and $e_0$ becomes a zero-row point of $\mathcal E'$ (\lk{lemma.13.4.8}{Lemma\nobreakspace 13.4.8\null }).
By \lk{section*.1458}{Theorem\nobreakspace 13.4.39\null \nobreakspace\textup{{\textup  {(ii)}}\null }}, there is a stratified PL product $H\colon F\times V\xrightarrow{\cong}\mathcal E'|_{W_0}$ as in~\lk{section*.1482}{\textup{{\textup  {(i)}}\null }} over a relatively open convex set $V\subseteq\R^a\times P\times P_{\mathrm{row}}$, with $N=\R^c$ and $\sigma=\pr_C|_F$, where $F\in\PLStrat$ is an open neighbourhood of $o=(0,0)$ in a positively homogeneous coordinate-flag row germ $\mathcal N$ with zero-row stratum $\{o\}$.

Put $v'_*=(\last_{a'}x'_0,u'_0,v'_0)$, where $v'_0$ is the value of $\xi'_{\mathrm{row}}$ at $s'_0$.
By \lk{definition.13.5.5}{Definition\nobreakspace 13.5.5\null }, there are a relatively open convex neighbourhood $V'\subseteq\R^{a'}\times P'\times P'_{\mathrm{row}}$ of $v'_*$, a PL map $\gamma\colon V'\to V$, and an open neighbourhood $D\subseteq\R^c\times C\times V'$ of $e'_0$ on which $\psi$ is $(x'_{\leq c},\nu,v')\mapsto(x'_{\leq c},\nu,\gamma(v'))$.
The convex set $V'$ is a connected PL manifold with boundary (\lk{lemma.11.2.40}{Lemma\nobreakspace 11.2.40\null }), so~\lk{section*.1482}{\textup{{\textup  {(i)}}\null }} for this formula on $\R^c\times C\times V'$ gives a stratified PL isomorphism $H_\gamma$ on $F\times V'$.
Since $H(\{o\}\times V)$ is the trace of the stratum through $e_0$, we have $H(o,\gamma(v'_*))=e_0$ and $H_\gamma(o,v'_*)=e'_0$.

Choose an open neighbourhood $O\subseteq F$ of $o$ and relatively open convex sets $V'_0\subseteq\R^{a'}\times P'$ and $V'_{\mathrm{row}}\subseteq P'_{\mathrm{row}}$ with $v'_*\in V'_0\times V'_{\mathrm{row}}\subseteq V'$ and $H_\gamma(O\times V'_0\times V'_{\mathrm{row}})\subseteq D$.
The zero row of $\mathcal N|_O$ has a row chart at $o$ (\lk{section*.1455}{Theorem\nobreakspace 13.4.38\null \nobreakspace\textup{{\textup  {(f)}}\null }}), of spatial dimension $0$ (\lk{lemma.13.2.17}{Lemma\nobreakspace 13.2.17\null }), that is, a chart $\theta\colon\Cone(L)\xrightarrow{\cong}J$ onto an open subset $J\subseteq O\cap\{\nu=0\}$ with $\theta(0)=o$, where $L=\varnothing$ if $c=0$.
The set $F_1=O\setminus\bigl((O\cap\{\nu=0\})\setminus J\bigr)$ is open in $O$, belongs to $\PLStrat$ (\lk{lemma.11.2.36}{Lemma\nobreakspace 11.2.36\null }), and has zero row $J$.
Put $W'=H_\gamma(F_1\times V'_0\times V'_{\mathrm{row}})\subseteq D$, an open neighbourhood of $e'_0$.
On $W'$, the partition transported from $\psi^*\mathcal E$ along the source row-reduction coordinates is the pullback of $\mathcal E'$ by the formula for $\psi$ on $D$ (\lk{section*.1381}{Lemma\nobreakspace 13.3.3\null \nobreakspace\textup{{\textup  {(i)}}\null }}).
Hence $H_\gamma$ restricts to a stratified PL isomorphism from $F_1\times V'_0\times V'_{\mathrm{row}}$ onto this partition over $V'_0\times V'_{\mathrm{row}}$, with $\nu\circ H_\gamma=\sigma\circ\pr_{F_1}$.

By \lk{lemma.13.4.9}{Lemma\nobreakspace 13.4.9\null } at $s'_0$, with $H'=H_\gamma$ and $\sigma'=\sigma|_{F_1}$, the factor $V'_{\mathrm{row}}$ is absorbed into the fibre $F_0=F_1\times V'_{\mathrm{row}}\in\PLStrat$, which gives the local product across rows over $V'_0\subseteq\R^{a'}\times P'$.
On the source zero row $\{\nu=0\}$, the map $(v',\ell)\mapsto H_\gamma(\theta(\ell),v')$ on $(V'_0\times V'_{\mathrm{row}})\times\Cone(L)$ gives a row chart at $e'_0$ of spatial dimension $a'=n'-c=a+n'-n$.
Its zero section $H_\gamma(\{o\}\times V'_0\times V'_{\mathrm{row}})$ is a piece of $(\psi|_{W'})^*\mathcal E$ contained in $\psi^{-1}(A_0)$, so it is the component of $\psi^{-1}(A_0)\cap W'$ through $e'_0$ (compare \lk{lemma.13.5.8}{Lemma\nobreakspace 13.5.8\null }).
\end{proof}

\begin{lemma}[Local trailing charts]
\label{lem:flfam-trailing-local-charts}
Let $\mathcal E$, $U$, $U'$, $\psi\colon U'\to U$, $e'_0$, $j$, $j'$, $a$, $a'$, $c$, and $A_0$ be as in \lk{definition.13.5.5}{Definition\nobreakspace 13.5.5\null }, and assume $\psi$ is trailing for $\mathcal E$ at $e'_0$.
\begin{enumerate}[label=\textup{(\roman*)}]
  \item\ilb{item:flfam-trailing-pullback-local-charts} There exist an open neighbourhood $W'\subseteq U'$ of $e'_0$, a connected relatively open neighbourhood $V'\subseteq\R^{a'}\times P'$ of $(\last_{a'}x'_0,u'_0)$, an object $F_0\in\PLStrat$, a PL map $\sigma'\colon F_0\to X'$, and a stratified PL isomorphism
  \[
    \widetilde H\colon F_0\times V'\xrightarrow{\;\cong\;}(\psi|_{W'})^*\mathcal E
  \]
  satisfying $(\last_{a'}x',\pr_{P'})\circ\widetilde H=\pr_{V'}$ and $s'\circ\widetilde H=\sigma'\circ\pr_{F_0}$.
  \item\ilb{item:flfam-trailing-local-charts-row-chart} For some open neighbourhood $W'_1\subseteq U'$ of $e'_0$, the restriction of $(\psi|_{W'_1})^*\mathcal E$ to the row $X'_{j'}\times P'$ has a row chart $\varphi'\colon V'_1\times\Cone(L)\xrightarrow{\cong}\bigl((\psi|_{W'_1})^*\mathcal E\bigr)|_{\R^{n'}\times X'_{j'}\times P'}$ at $e'_0$ of spatial dimension $a'=a-(n-n')$ (\lk{definition.13.2.16}{Definition\nobreakspace 13.2.16\null }), whose zero section $\varphi'(V'_1\times\{0\})$ is the connected component of $\psi^{-1}(A_0)\cap W'_1$ through $e'_0$.
\end{enumerate}
\end{lemma}
\begin{proof}[prf:flfam-trailing-local-charts]
The trailing specialization of \lk{lemma.13.5.7}{Lemma\nobreakspace 13.5.7\null } gives the local product by substituting only the free trailing and parameter variables. Transport the product from the source row-reduction coordinates and absorb the source row parameters into its fibre as in \lk{section*.1483}{Lemma\nobreakspace 13.5.7\null \nobreakspace\textup{{\textup  {(ii)}}\null }}.
Its restriction to the source row is the asserted row chart, with zero section the component of $\psi^{-1}(A_0)\cap W'_1$ through $e'_0$.
\end{proof}

\begin{lemma}[Trailing-map pullback of coordinate-flag row germs]
\label{lem:flfam-trailing-pullback}
Let $\mathcal E$, $U$, $U'$, and $\psi\colon U'\to U$ be as in \lk{definition.13.5.5}{Definition\nobreakspace 13.5.5\null }, and assume $\psi$ is trailing for $\mathcal E$.
\begin{enumerate}[label=\textup{(\roman*)}]
  \item\ilb{item:flfam-trailing-pullback-global} The component pullback $\psi^*\mathcal E$ is a coordinate-flag row germ on $U'$ whose stratum through $e'_0\in U'$ has relative spatial dimension $a'=a-(n-n')$ (where $a$ is the relative spatial dimension of $\mathcal E$ at $\psi(e'_0)$).
  \item\ilb{item:flfam-trailing-pullback-flagged} When $X'=\DSt{k'}$ and $U'\subseteq\Omega'\times\DSt{k'}\times P'$ for an open box $\Omega'\subseteq\R^{n'}$ (\lk{notation.13.2.2}{Notation\nobreakspace 13.2.2\null }), $\psi^*\mathcal E$ is flagged-stratified (\lk{definition.13.2.25}{Definition\nobreakspace 13.2.25\null }); if $\mathcal E$ has dimension threshold $r\geq n-n'$, then $\psi^*\mathcal E$ has dimension threshold $r-(n-n')$.
\end{enumerate}
\end{lemma}
\begin{proof}[prf:flfam-trailing-pullback]
\emph{Assertion~\lk{section*.1488}{\textup{{\textup  {(i)}}\null }}.}
The equation $k'-j'=k-j$ of \lk{definition.13.5.5}{Definition\nobreakspace 13.5.5\null } forces $j'=j+k'-k$ for every row $X_j\times P$, so $\psi^*\mathcal E$ refines the rows of $X'\times P'$.
Label each point of $U'$ by the stratum of $\mathcal E$ containing its image, so that $\psi^*\mathcal E$ is the partition into components of the label loci (\lk{definition.13.2.9}{Definition\nobreakspace 13.2.9\null }).
Choose a triangulation of $U$ compatible with $\mathcal E$ (\lk{lemma.11.5.3}{Lemma\nobreakspace 11.5.3\null }).
By \lk{lemma.11.1.14}{Lemma\nobreakspace 11.1.14\null }, $U'$ has a triangulation on each simplex of which $\psi$ is affine into a simplex of $U$.
An affine map of simplices sends the relative interior of its source into the relative interior of one face, so the label is constant on every relatively open simplex of $U'$, and $U'$ is a labelled polyhedron (\lk{definition.11.2.6}{Definition\nobreakspace 11.2.6\null }).

At every $e'_0\in U'$, \lk{section*.1485}{Lemma\nobreakspace 13.5.8\null \nobreakspace\textup{{\textup  {(i)}}\null }} identifies $\psi^*\mathcal E$ near $e'_0$ with a product $F_0\times V'$, where $F_0\in\PLStrat$ and $V'$ is open in the PL manifold with boundary $\R^{a'}\times P'$.
Since $F_0\times V'\in\PLStrat$ (\lk{lemma.11.2.40}{Lemma\nobreakspace 11.2.40\null }, \lk{lemma.11.2.37}{Lemma\nobreakspace 11.2.37\null }), it has a basic chart there with compact link in $\PLStrat$, which is a labelled basic chart of $U'$ at $e'_0$ (\lk{lemma.11.2.3}{Lemma\nobreakspace 11.2.3\null }).
Hence $\psi^*\mathcal E\in\PLStrat$ (\lk{lemma.11.3.11}{Lemma\nobreakspace 11.3.11\null }).

Let $A'$ be a stratum of $\psi^*\mathcal E$ over $S'=X'_{j'}\times P'$, let $e'_0\in A'$, and let $A_0$ be the stratum of $\mathcal E$ containing $\psi(e'_0)$, of relative spatial dimension $a$.
By \lk{section*.1486}{Lemma\nobreakspace 13.5.8\null \nobreakspace\textup{{\textup  {(ii)}}\null }}, there are an open neighbourhood $W'_1\subseteq U'$ of $e'_0$ and a cone chart
\[
  \varphi'\colon V'_1\times\Cone(L)\xrightarrow{\;\cong\;}(\psi^*\mathcal E)\big|_{W'_1\cap(\R^{n'}\times S')}
\]
of spatial dimension $a'=a-(n-n')$ whose zero section is the component of $\psi^{-1}(A_0)\cap W'_1$ through $e'_0$.
In particular, $\varphi'(V'_1\times\{0\})\subseteq A'\cap W'_1$.
Conversely, suppose that $\varphi'(v,\nu)\in A'$ with $\nu\neq0$.
For $0<\tau\leq1$ the points $\tau\nu$ lie in one piece of $\Cone(L)$ (\lk{definition.11.2.15}{Definition\nobreakspace 11.2.15\null }), so the path $\tau\mapsto\varphi'(v,\tau\nu)$, $0\leq\tau\leq1$, stays in $\psi^{-1}(A_0)\cap W'_1$.
It ends in the zero section, so $\varphi'(v,\nu)$ lies in the zero section, which contradicts the injectivity of $\varphi'$.
Hence $\varphi'(V'_1\times\{0\})=A'\cap W'_1$, and $\varphi'$ is a row chart at $e'_0$ (\lk{definition.13.2.16}{Definition\nobreakspace 13.2.16\null }).
Therefore $\psi^*\mathcal E$ is a coordinate-flag row germ on $U'$, and $A'$ has relative spatial dimension $a'$ (\lk{definition.13.4.5}{Definition\nobreakspace 13.4.5\null }).

\emph{Assertion~\lk{section*.1489}{\textup{{\textup  {(ii)}}\null }}.}
By~\lk{section*.1488}{\textup{{\textup  {(i)}}\null }} and \lk{section*.1466}{Lemma\nobreakspace 13.4.45\null \nobreakspace\textup{{\textup  {(i)}}\null }}, $\psi^*\mathcal E$ is flagged-stratified on $U'$, a condition that does not depend on the open box $\Omega'$ with $U'\subseteq\Omega'\times\DSt{k'}\times P'$.
If $\mathcal E$ has dimension threshold $r\geq n-n'$ (\lk{notation.13.2.22}{Notation\nobreakspace 13.2.22\null }), then every stratum of $\psi^*\mathcal E$ has relative spatial dimension $a-(n-n')\geq r-(n-n')$ with $0\leq r-(n-n')\leq n'$, which is the asserted threshold (\lk{definition.13.2.13}{Definition\nobreakspace 13.2.13\null }).
\end{proof}

\begin{lemma}[Trailing pullback on closed coordinate rectangles]
\label{lem:flfam-trailing-pullback-rectangles}
In the setting of \lk{lemma.13.5.9}{Lemma\nobreakspace 13.5.9\null } with $n'\geq1$, let $D'=\prod_{i=1}^{n'}[c_i^-,c_i^+]\subseteq\R^{n'}$ ($c_i^-<c_i^+$) satisfy $D'\times X'\times P'\subseteq U'$.
Assume that at every $(x'_0,s'_0,u'_0)\in D'\times X'\times P'$ with active face set $J=\{i:x'_{0,i}\in\{c_i^-,c_i^+\}\}$, the stratum of $\psi^*\mathcal E$ has relative spatial dimension $a'$ satisfying $J\subseteq\{n'-a'+1,\ldots,n'\}$.
Then the refinement of $(\psi^*\mathcal E)|_{D'\times X'\times P'}$ by the signed open faces of $D'$ (taking connected components) belongs to $\PLStrat$ and restricts to $(\psi^*\mathcal E)|_{\operatorname{int}(D')\times X'\times P'}$ on $\operatorname{int}(D')\times X'\times P'$.
\end{lemma}
\begin{proof}[prf:flfam-trailing-pullback-rectangles]
The sets $D'\times X'\times P'$ and $\{x'_i=c_i^\pm\}\cap U'$ ($1\leq i\leq n'$) are finitely many closed subpolyhedra of $U'$ (\lk{lemma.11.1.24}{Lemma\nobreakspace 11.1.24\null }); taking a common refinement (\lk{section*.1240}{Lemma\nobreakspace 11.1.13\null \nobreakspace\textup{{\textup  {(i)}}\null }}) of a compatible locally finite triangulation of $\psi^*\mathcal E$ with triangulations of $U'$ containing these closed subpolyhedra as subcomplexes and restricting to $D'\times X'\times P'$ yields a locally finite triangulation of $D'\times X'\times P'$ whose relative simplex interiors each lie in one stratum of $\psi^*\mathcal E$ and one signed open face of $D'$.
At every $e'_0=(x'_0,s'_0,u'_0)\in D'\times X'\times P'$ with active face set $J$ and relative spatial dimension $a'$, take $\widetilde H\colon F_0\times V'\xrightarrow{\cong}(\psi|_{W'})^*\mathcal E$ from \lk{section*.1485}{Lemma\nobreakspace 13.5.8\null \nobreakspace\textup{{\textup  {(i)}}\null }}.
Since $J\subseteq\{n'-a'+1,\ldots,n'\}$, every active coordinate $x'_i$ ($i\in J$) belongs to the $\R^{a'}$-factor of $V'\subseteq\R^{a'}\times P'$.
Shrinking $F_0$ and $V'$ to avoid all inactive faces of $\partial D'$ and to split $V'=V'_{\mathrm{free}}\times\prod_{i\in J}(x'_{0,i}-\varepsilon,x'_{0,i}+\varepsilon)\times V'_{P'}$, restricting $\widetilde H$ to $D'\times X'\times P'$ and refining by the signed open faces of $D'$ replaces $\prod_{i\in J}(x'_{0,i}-\varepsilon,x'_{0,i}+\varepsilon)$ by $[0,\varepsilon)_{\mathrm{st}}^J$, matching local connected components by frontier separation of equal-dimensional strata in $F_0$ (\lk{section*.1297}{Proposition\nobreakspace 11.2.31\null \nobreakspace\textup{{\textup  {(ii)}}\null }}).
Because $F_0\times[0,\varepsilon)_{\mathrm{st}}^J\times V'_{\mathrm{free}}\times V'_{P'}\in\PLStrat$ (\lk{section*.1325}{Lemma\nobreakspace 11.4.8\null \nobreakspace\textup{{\textup  {(i)}}\null }}, \lk{lemma.11.2.36}{Lemma\nobreakspace 11.2.36\null }, \lk{proposition.11.4.3}{Proposition\nobreakspace 11.4.3\null }, \lk{lemma.11.2.40}{Lemma\nobreakspace 11.2.40\null }, \lk{lemma.11.2.37}{Lemma\nobreakspace 11.2.37\null }), this yields basic conical charts everywhere, and \lk{lemma.11.3.11}{Lemma\nobreakspace 11.3.11\null } places the refinement in $\PLStrat$, restricting to $(\psi^*\mathcal E)|_{\operatorname{int}(D')\times X'\times P'}$ on $\operatorname{int}(D')\times X'\times P'$.
\end{proof}

\begin{counterexample}[Normal-dependent parameter substitutions destroy flag structure]
\label{cex:flfam-normal-dependent-substitution}
Let $\mathcal E$ be the partition of $\R_x\times[-1,1]_t$ into the three subsets $\{x<t\}$, $\{x=t\}$, and $\{x>t\}$; it is a flagged-stratified family over the parameter polytope $[-1,1]$ (\lk{definition.13.2.25}{Definition\nobreakspace 13.2.25\null }).
On the open subset $U'=\{(x,s):\abs{s}<1/2,\ \abs{x+s}<1\}$ of $\R\times[-1/2,1/2]$, let $\psi\colon U'\to\R\times[-1,1]$ be the affine map $\psi(x,s)=(x,x+s)$.
Then the component pullback $\psi^*\mathcal E$ fails degree-$0$ open-skeleton submersion (\lk{definition.13.2.19}{Definition\nobreakspace 13.2.19\null }), hence is not a coordinate-flag row germ over the parameter polytope $[-1/2,1/2]$ (\lk{definition.13.4.5}{Definition\nobreakspace 13.4.5\null }).
\end{counterexample}
\begin{proof}[prf:flfam-normal-dependent-substitution]
The PL flag homeomorphism $(x,t)\mapsto(x-t,t)$ over $[-1,1]$ carries $\mathcal E$ to the product of $[-1,1]$ with the line partitioned into $\{x<0\}$, $\{0\}$, and $\{x>0\}$.
This product belongs to $\PLStrat$ (\lk{lemma.11.2.37}{Lemma\nobreakspace 11.2.37\null }) and has a row chart at every point, of spatial dimension $0$ on $\{0\}\times[-1,1]$ and $1$ elsewhere, so it is flagged-stratified (\lk{corollary.13.4.44}{Corollary\nobreakspace 13.4.44\null }).
Hence $\mathcal E$ is flagged-stratified (\lk{section*.1476}{Lemma\nobreakspace 13.5.4\null \nobreakspace\textup{{\textup  {(i)}}\null }}, \lk{proposition.13.5.3}{Proposition\nobreakspace 13.5.3\null }).

Under $\psi(x,s)=(x,x+s)$, the three pieces pull back to $\{s>0\}\cap U'$, $\{s=0\}\cap U'$, and $\{s<0\}\cap U'$.
The middle piece $A'=\{s=0\}\cap U'=(-1,1)\times\{0\}$ projects to $\{0\}$ in the parameter coordinate $s\in(-1/2,1/2)$; hence $\pr_s\colon U'\to(-1/2,1/2)$ cannot admit a local product chart preserving $A'$ over any open neighbourhood of $0$ in $(-1/2,1/2)$, violating degree-$0$ piecewise open-skeleton submersion (\lk{definition.13.2.19}{Definition\nobreakspace 13.2.19\null }).
By \lk{lemma.13.2.20}{Lemma\nobreakspace 13.2.20\null }, $\psi^*\mathcal E$ has no row chart at some point, so it is not a coordinate-flag row germ.
\end{proof}

\subsection{Coordinate changes}\label{sec:flfam-hc-clocks}

\begin{lemma}[Substitution in a comparison family]
\label{lem:flfam-comparison-substitution}
Let $X,Y,B,V,Q$ be polyhedra, let $p_X\colon X\to B$ and $p_Y\colon Y\to B$ be PL maps, and let
\[
  F\colon X\times V\xrightarrow{\;\cong\;}Y\times V,
  \qquad
  F(x,v)=\bigl(f_v(x),v\bigr),
\]
be a PL isomorphism over $V$ such that, for every $(x,v)\in X\times V$, $p_Y(f_v(x))=p_X(x)$.
For every PL map $\sigma\colon B\times Q\to V$, the map
\[
  \widetilde F\colon X\times Q\xrightarrow{\;\cong\;}Y\times Q,
  \qquad
  \widetilde F(x,q)=\bigl(f_{\sigma(p_X(x),q)}(x),q\bigr),
\]
is a PL isomorphism over $B\times Q$, with inverse $(y,q)\mapsto(f_{\sigma(p_Y(y),q)}^{-1}(y),q)$.
If $D\subseteq X\times V$ and $D'\subseteq Y\times V$ satisfy $F(D)=D'$, then $\widetilde F(D_\sigma)=D'_\sigma$, where
\[
  D_\sigma=\bigl\{(x,q)\in X\times Q:(x,\sigma(p_X(x),q))\in D\bigr\},
  \qquad
  D'_\sigma=\bigl\{(y,q)\in Y\times Q:(y,\sigma(p_Y(y),q))\in D'\bigr\}.
\]
\end{lemma}
\begin{proof}[prf:flfam-comparison-substitution]
By \lk{section*.1241}{Lemma\nobreakspace 11.1.13\null \nobreakspace\textup{{\textup  {(ii)}}\null }}, \lk{lemma.11.1.23}{Lemma\nobreakspace 11.1.23\null }, and \lk{lemma.11.1.24}{Lemma\nobreakspace 11.1.24\null }, both $\widetilde F$ and $(y,q)\mapsto(f_{\sigma(p_Y(y),q)}^{-1}(y),q)$ are PL compositions.
Since $p_Y(f_v(x))=p_X(x)$, both evaluate $\sigma$ at the same point of $B\times Q$.
Hence they are mutually inverse over $B\times Q$, and $(x,q)\in D_\sigma$ if and only if $\widetilde F(x,q)\in D'_\sigma$.
\end{proof}

\begin{corollary}[Relative correction on a parameter retract]
\label{cor:flfam-relative-correction}
Let $P$ be a polyhedron, let $r\colon P\to R$ be a PL retraction onto a closed subpolyhedron $R\subseteq P$, let $p_X\colon X\to B$ and $p_Y\colon Y\to B$ be PL maps, and let $A\subseteq X$ be a subset.
Let
\begin{equations*}[rL1rL]
  G&\colon X\times P\xrightarrow{\ \cong\ }Y\times P,
  & (x,p)&\longmapsto(G_p(x),p),\\
  K&\colon X\times R\xrightarrow{\ \cong\ }Y\times R,
  & (x,p)&\longmapsto(K_p(x),p)
\end{equations*}
be PL isomorphisms over $B\times P$ and $B\times R$, respectively, satisfying
\[
  K_p|_A=G_p|_A\quad(p\in R).
\]
Then the map
\[
  \widetilde G\colon X\times P\xrightarrow{\ \cong\ }Y\times P,
  \qquad (x,p)\longmapsto\bigl((G_p\circ G_{r(p)}^{-1}\circ K_{r(p)})(x),p\bigr)
\]
is a PL isomorphism over $B\times P$ satisfying
\[
  \widetilde G|_{X\times R}=K,\qquad
  \widetilde G|_{A\times P}=G|_{A\times P}.
\]
\end{corollary}
\begin{proof}[prf:flfam-relative-correction]
For $p\in R$, put $d_p=G_p^{-1}\circ K_p$.
Then $(G|_{X\times R})^{-1}\circ K\colon(x,p)\mapsto(d_p(x),p)$ is a PL automorphism of $X\times R$ over $B\times R$ fixing $A\times R$ pointwise.
Applying \lk{lemma.13.5.12}{Lemma\nobreakspace 13.5.12\null } with $\sigma(b,p)=r(p)$ yields the PL automorphism $(x,p)\mapsto(d_{r(p)}(x),p)$ over $B\times P$.
Postcomposing with $G$ gives $\widetilde G$.
Since $r|_R=\id_R$, $\widetilde G$ agrees with $K$ over $R$; since $d_{r(p)}|_A=\id_A$, it agrees with $G$ on $A\times P$.
\end{proof}

\begin{construction}[Coordinatewise rescaling homotopy]
\label{con:flfam-sequential-rescaling}
Let $k\geq0$, and let $\lambda=(\lambda_1,\ldots,\lambda_k)$ be real weights satisfying
\[
  1=\lambda_0\geq\lambda_1\geq\cdots\geq\lambda_k>0.
\]
We use the cumulative coordinates of \lk{convention.13.4.3}{Convention\nobreakspace 13.4.3\null }.
Define the \emph{affine rescaling} $e_\lambda\colon\Delta^k\to\R^k$ and the \emph{coordinatewise rescaling homotopy} $b_\lambda\colon\Delta^k\times[0,1]\to\R^k$, writing $b_{\lambda,s}=b_\lambda(-,s)$, by the formulas
\[
  T_i\bigl(e_\lambda(t)\bigr)=\lambda_i T_i(t),
  \qquad
  T_i\bigl(b_{\lambda,s}(t)\bigr)=\max\bigl(\lambda_i T_i(t),\,T_i(t)-s\bigr)
  \qquad(1\leq i\leq k),
\]
for $(t,s)\in\Delta^k\times[0,1]$, with $e_\lambda=b_{\lambda,s}=\id_{\Delta^0}$ when $k=0$.
For every integer $0\leq m<k$ and every $\varepsilon\in(0,1)$, write
\[
  \lambda^{(m,\varepsilon)}=(\underbrace{1,\ldots,1}_{m},\,\underbrace{\varepsilon,\ldots,\varepsilon}_{k-m}).
\]
\end{construction}

\begin{lemma}[The rescaling homotopy is a stratified homotopy from the identity to $e_\lambda$]
\label{lem:flfam-sequential-rescaling}
Let $k\geq0$, let $1=\lambda_0\geq\lambda_1\geq\cdots\geq\lambda_k>0$, and let $e_\lambda$ and $b_\lambda$ be as in \lk{construction.13.5.14}{Construction\nobreakspace 13.5.14\null }.
\begin{enumerate}[label=\textup{(\roman*)}]
  \item\ilb{item:flfam-sequential-rescaling-piecewise-linear-endpoints} One has $e_\lambda(\Delta^k)\subseteq\Delta^k$ and $b_\lambda(\Delta^k\times[0,1])\subseteq\Delta^k$.
  The maps $e_\lambda$ and $b_\lambda$ are jointly PL, with $b_{\lambda,0}=\id_{\DSt{k}}$ and $b_{\lambda,1}=e_\lambda$, and $e_\lambda\colon\DSt{k}\xrightarrow{\cong}e_\lambda(\DSt{k})$ is an affine PL embedding.
  For every $1\leq i\leq k$ and every $(t,s)\in\Delta^k\times[0,1]$, one has
  \[
    \lambda_i T_i(t)\leq T_i\bigl(b_{\lambda,s}(t)\bigr)\leq T_i(t).
  \]
  For every $s\in[0,1]$, $b_{\lambda,s}$ preserves $\{T_i=0\}$ for every $1\leq i\leq k$ and $\Row_m^k$ for every $0\leq m\leq k$.
  Hence $b_\lambda\colon\DSt{k}\times[0,1]\to\DSt{k}$ is a stratified PL map sending $\Row_m^k\times[0,1]$ into $\Row_m^k$ for every $0\leq m\leq k$; in particular, for every $s\in[0,1]$, $b_{\lambda,s}(e_0)=e_0$.
  \item\ilb{item:flfam-sequential-rescaling-tail-factor} Let $0\leq m\leq k$ and assume $\lambda_1=\cdots=\lambda_m=1$.
  Then for every $s\in[0,1]$, $b_{\lambda,s}$ fixes $T_1,\ldots,T_m$ identically and fixes the face $\Delta^{[0,m]}=\{t\in\Delta^k:T_{m+1}(t)=0\}$ pointwise; moreover, for every $1\leq r\leq m$, setting $\Delta^{[r,k]}=\{t\in\Delta^k:T_r(t)=1\}$, one has $b_{\lambda,s}(\Delta^{[r,k]})\subseteq\Delta^{[r,k]}$.
\end{enumerate}
\end{lemma}
\begin{proof}[prf:flfam-sequential-rescaling]
When $k=0$, $e_\lambda=b_{\lambda,s}=\id_{\Delta^0}$ and all coordinate conditions hold vacuously; assume $k\geq1$.

\emph{Assertion~\lk{section*.1495}{\textup{{\textup  {(i)}}\null }}.}
Fix $t\in\Delta^k$ with cumulative heights $1\geq u_1\geq\cdots\geq u_k\geq0$ and fix $s\in[0,1]$.
For every $1\leq i\leq k$, put $v_i=\max(\lambda_i u_i,u_i-s)$.
Because $0<\lambda_i\leq1$ and $s\geq0$, for every $1\leq i\leq k$ we have $0\leq\lambda_i u_i\leq v_i\leq u_i\leq1$.
For every $1\leq i<k$, the inequalities $\lambda_i\geq\lambda_{i+1}>0$ and $u_i\geq u_{i+1}\geq0$ yield $\lambda_i u_i\geq\lambda_{i+1}u_{i+1}$ and $u_i-s\geq u_{i+1}-s$, hence $v_i\geq v_{i+1}$.
Thus $b_{\lambda,s}(t)\in\Delta^k$, and setting $s=1$ gives $e_\lambda(t)\in\Delta^k$.
Each coordinate of $b_\lambda$ is a finite maximum of affine functions on the compact polytope $\Delta^k\times[0,1]$, so $b_\lambda$ and $e_\lambda=b_{\lambda,1}$ are jointly PL (\lk{proposition.A.11.2}{Proposition\nobreakspace A.11.2\null }).
Since every $\lambda_i>0$, the affine map $e_\lambda$ is injective on the compact polyhedron $\Delta^k$, hence is a PL embedding (\lk{section*.1248}{Lemma\nobreakspace 11.1.17\null \nobreakspace\textup{{\textup  {(ii)}}\null }}).

At $s=0$, for every $1\leq i\leq k$, the inequalities $\lambda_i\leq1$ and $u_i\geq0$ give $\lambda_i u_i\leq u_i=u_i-0$, so $b_{\lambda,0}=\id_{\DSt{k}}$.
At $s=1$, for every $1\leq i\leq k$, the inequality $u_i\leq1$ gives $u_i-1\leq0\leq\lambda_i u_i$, so $b_{\lambda,1}=e_\lambda$.
Since $\lambda_i>0$, the bounds $\lambda_i u_i\leq v_i\leq u_i$ show that $v_i=0$ if and only if $u_i=0$.
Hence $b_{\lambda,s}$ preserves every cumulative zero locus $\{T_i=0\}$ ($1\leq i\leq k$), and therefore preserves every row $\Row_m^k$ ($0\leq m\leq k$) by \lk{lemma.13.4.2}{Lemma\nobreakspace 13.4.2\null }; in particular, $b_{\lambda,s}(e_0)=e_0$.

\emph{Assertion~\lk{section*.1496}{\textup{{\textup  {(ii)}}\null }}.}
Assume $\lambda_1=\cdots=\lambda_m=1$, and fix $(t,s)\in\Delta^k\times[0,1]$.
For every $1\leq i\leq m$, we have $T_i(b_{\lambda,s}(t))=\max(T_i(t),T_i(t)-s)=T_i(t)$.
If $t\in\Delta^{[0,m]}=\{T_{m+1}=0\}$, then for every $i>m$ we have $T_i(t)=0$, hence $T_i(b_{\lambda,s}(t))=0=T_i(t)$ by~\lk{section*.1495}{\textup{{\textup  {(i)}}\null }}; thus $b_{\lambda,s}(t)=t$.
For every $1\leq r\leq m$, if $T_r(t)=1$, then $T_r(b_{\lambda,s}(t))=T_r(t)=1$, so $b_{\lambda,s}(\Delta^{[r,k]})\subseteq\Delta^{[r,k]}$.
\end{proof}

\begin{definition}[Flag cuts]
\label{def:flfam-flag-cut}
Let $k\geq0$.
\emph{Scale constants} are real numbers $1=\lambda_0>\lambda_1>\cdots>\lambda_k>0$.
Their \emph{flag cut} is the image $S_\lambda=e_\lambda(\Delta^k)\subseteq\Delta^k$ of the affine rescaling $e_\lambda$ (\lk{construction.13.5.14}{Construction\nobreakspace 13.5.14\null }, \lk{section*.1495}{Lemma\nobreakspace 13.5.15\null \nobreakspace\textup{{\textup  {(i)}}\null }}).
\end{definition}

\begin{construction}[Interval changes]
\label{con:flfam-interval-change}
Write $x_+=\max(x,0)$ for $x\in\R$.
For real numbers $a,b>0$, define the \emph{interval change} $\operatorname{Ivl}_{a,b}\colon[0,a]\to[0,b]$ as follows:
\begin{enumerate}[label=\textup{(\arabic*)}]
  \item If $a\leq b$, let $n\in\Z_{\geq1}$ be the unique integer with $na\leq b<(n+1)a$, put $u_0=(n+1)a-b\in(0,a]$, and set
  \[
    \operatorname{Ivl}_{a,b}(u)=nu+(u-u_0)_+
    \qquad(0\leq u\leq a).
  \]
  \item If $b<a$, let $n\in\Z_{\geq1}$ be the unique integer with $nb\leq a<(n+1)b$, put $v_0=(n+1)b-a\in(0,b]$, and set
  \[
    \operatorname{Ivl}_{a,b}(u)=\min\Bigl(\frac{u}{n},\;\frac{u+v_0}{n+1}\Bigr)
    \qquad(0\leq u\leq a).
  \]
\end{enumerate}
For $a=b=0$, set $\operatorname{Ivl}_{0,0}=\id_{\{0\}}$.
\end{construction}

\begin{lemma}[Bounded-ratio PL interval changes]
\label{lem:flfam-interval-mass-change}
For all $a,b>0$, the interval change $\operatorname{Ivl}_{a,b}\colon[0,a]\xrightarrow{\cong}[0,b]$ of \lk{construction.13.5.17}{Construction\nobreakspace 13.5.17\null } is a strictly increasing homeomorphism satisfying $\operatorname{Ivl}_{b,a}=\operatorname{Ivl}_{a,b}^{-1}$ and $\operatorname{Ivl}_{a,a}=\id_{[0,a]}$.
Moreover:
\begin{enumerate}[label=\textup{(\roman*)}]
  \item\ilb{item:flfam-interval-mass-change-homogeneity-piecewise-linearity} $(a,b,u)\mapsto\operatorname{Ivl}_{a,b}(u)$ is positively homogeneous, locally PL on $\{(a,b,u):a,b>0,\ 0\leq u\leq a\}$, and PL on the bounded-ratio cone $\{(a,b,u):a/N\leq b\leq Na,\ 0\leq u\leq a\}$ for every integer $N\geq1$; this cone contains the origin;
  \item\ilb{item:flfam-interval-mass-change-uniform-bounds-distortion} for every integer $N\geq1$, all $a,b\geq0$ with $a/N\leq b\leq Na$, and all $0\leq u\leq u'\leq a$,
  \[
    N^{-1}(u'-u)\leq\operatorname{Ivl}_{a,b}(u')-\operatorname{Ivl}_{a,b}(u)\leq N(u'-u);
  \]
  \item\ilb{item:flfam-interval-mass-change-integral-reciprocal-integral-ratios} if $c\in\Z_{\geq1}$ or $c^{-1}\in\Z_{\geq1}$, then for every $a\geq0$ and every $0\leq u\leq a$, $\operatorname{Ivl}_{a,ca}(u)=cu$;
  \item\ilb{item:flfam-interval-mass-change-monotonicity-relative-length} for every pair $(a,b)$ with $a,b>0$ or $a=b=0$ and every $0\leq u\leq a$, $\operatorname{Ivl}_{a,b}(u)\leq u$ when $b\leq a$, and $\operatorname{Ivl}_{a,b}(u)\geq u$ when $b\geq a$.
\end{enumerate}
\end{lemma}
\begin{proof}[prf:flfam-interval-mass-change]
For each integer $n\geq1$ and all $a,b\geq0$ with $na\leq b\leq(n+1)a$, the formula $f_n(a,b,u)=nu+(u-u_0)_+$ with $u_0=(n+1)a-b\in[0,a]$ is positively homogeneous and satisfies $f_n(a,b,0)=0$ and $f_n(a,b,a)=b$.
For fixed $a,b>0$ in this closed sector, $u\mapsto f_n(a,b,u)$ is strictly increasing with slope $n$ on $[0,u_0]$ and slope $n+1$ on $[u_0,a]$.
At $b=na$ we have $u_0=a$ and $f_n(a,na,u)=nu$; at $b=(n+1)a$ we have $u_0=0$ and $f_n(a,(n+1)a,u)=(n+1)u$.
Hence adjacent closed sectors agree on shared boundary rays, $\operatorname{Ivl}_{a,a}=\id_{[0,a]}$, and every $f_n$ agrees with $\operatorname{Ivl}_{a,b}$ on $\{na\leq b\leq(n+1)a,\ 0\leq u\leq a\}$, including at the origin.

Likewise, for each integer $n\geq1$ and all $a,b\geq0$ with $nb\leq a\leq(n+1)b$, the formula $g_n(a,b,u)=\min(u/n,(u+v_0)/(n+1))$ with $v_0=(n+1)b-a\in[0,b]$ is positively homogeneous and agrees with $u/n$ on $[0,nv_0]$ and with $(u+v_0)/(n+1)$ on $[nv_0,a]$.
At $a=nb$ we have $v_0=b$ and $g_n(nb,b,u)=u/n$; at $a=(n+1)b$ we have $v_0=0$ and $g_n((n+1)b,b,u)=u/(n+1)$.
Hence adjacent closed sectors agree on shared boundary rays and with $\operatorname{Ivl}_{a,b}$ on $\{nb\leq a\leq(n+1)b,\ 0\leq u\leq a\}$, including at the origin.
For $0<b<a$ with $nb\leq a<(n+1)b$, direct evaluation on $[0,v_0]$ and $[v_0,b]$ gives $\operatorname{Ivl}_{a,b}\circ\operatorname{Ivl}_{b,a}=\id_{[0,b]}$, and direct evaluation on $[0,nv_0]$ and $[nv_0,a]$ gives $\operatorname{Ivl}_{b,a}\circ\operatorname{Ivl}_{a,b}=\id_{[0,a]}$.
Therefore, for all $a,b>0$, $\operatorname{Ivl}_{a,b}\colon[0,a]\xrightarrow{\cong}[0,b]$ is a strictly increasing homeomorphism with inverse $\operatorname{Ivl}_{b,a}$.

Each closed sector $\{na\leq b\leq(n+1)a,\ 0\leq u\leq a\}$ splits along $u=u_0$ into two polyhedral cones on which $f_n$ is linear, and each reflected sector $\{nb\leq a\leq(n+1)b,\ 0\leq u\leq a\}$ splits along $u=nv_0$ into two polyhedral cones on which $g_n$ is linear.
For fixed $N\geq1$, finitely many of these cones cover the bounded-ratio cone $\{a/N\leq b\leq Na,\ 0\leq u\leq a\}$.
Cutting them by the hyperplanes $a=m$ ($m\in\Z_{\geq0}$) gives a locally finite cover of the bounded-ratio cone by compact convex cells, on each of which $(a,b,u)\mapsto\operatorname{Ivl}_{a,b}(u)$ is affine, so this map is PL there (\lk{proposition.A.11.2}{Proposition\nobreakspace A.11.2\null }, \lk{proposition.A.11.13}{Proposition\nobreakspace A.11.13\null }).
If $a,b>0$ and $N>\max\{a/b,b/a\}$, the bounded-ratio cone for $N$ is a neighbourhood of every $(a,b,u)$ with $0\leq u\leq a$ in $\{a,b>0,\ 0\leq u\leq a\}$.
This proves~\lk{section*.1498}{\textup{{\textup  {(i)}}\null }}.
When $N\in\Z_{\geq1}$ and $a/N\leq b\leq Na$, all active slopes lie in $[N^{-1},N]$, giving~\lk{section*.1499}{\textup{{\textup  {(ii)}}\null }}.
On integer and reciprocal rays $b=ca$ the boundary evaluations above give $\operatorname{Ivl}_{a,ca}(u)=cu$, proving~\lk{section*.1500}{\textup{{\textup  {(iii)}}\null }}.
All slopes are at least $1$ on $b\geq a$ and at most $1$ on $b\leq a$, giving~\lk{section*.1501}{\textup{{\textup  {(iv)}}\null }}.
\end{proof}

\section{Compact pasting families and escape families}\label{sec:flfam-pasting-escape}

Compact pasting families and escape families are flagged-stratified families (\lk{definition.13.2.25}{Definition\nobreakspace 13.2.25\null }), whose definition assumes no conicality.
By \lk{corollary.13.4.44}{Corollary\nobreakspace 13.4.44\null }, they lie in $\PLStrat$, with their pieces as strata, and admit row charts.

\begin{notation}[Signed index sets, coordinate deletion, and insertion]
\label{not:flfam-signed-index-sets}
For $n\geq0$, let $\mathcal F_n$ be the finite poset of pairs $(J,\epsilon)$ with $\varnothing\neq J\subseteq\{1,\ldots,n\}$ and $\epsilon\in\{-,+\}^J$ ($\mathcal F_0=\varnothing$), ordered by $(J_1,\epsilon_1)\leq(J_2,\epsilon_2)$ whenever $J_1\subseteq J_2$ and $\epsilon_2|_{J_1}=\epsilon_1$ (identifying $\pm$ with $\pm1$).
For $J\subseteq\{1,\ldots,n\}$, $\epsilon\in\{-,+\}^J$, and $c\in\R$:
\begin{enumerate}[label=\textup{(\arabic*)}]
  \item\ilb{item:flfam-signed-index-sets-deletion} write $p_J\colon\R^n\to\R^{n-\abs{J}}$ for deletion of the $J$-coordinates (with $p_\varnothing=\id_{\R^n}$);
  \item\ilb{item:flfam-signed-index-sets-insertion} write $\iota_{J,c}^\epsilon\colon\R^{n-\abs{J}}\to\R^n$ for insertion of $x_j=\epsilon_j c$ at every $j\in J$ and placement of the remaining coordinates in increasing order (with $\iota_{\varnothing,c}^{()}=\id_{\R^n}$);
  \item\ilb{item:flfam-signed-index-sets-reindexing} for $K\subseteq\{1,\ldots,n\}\setminus J$ and $\eta\in\{-,+\}^K$, write $K^{\setminus J}\subseteq\{1,\ldots,n-\abs{J}\}$ for the image of $K$ under the unique order-preserving bijection $\{1,\ldots,n\}\setminus J\xrightarrow{\cong}\{1,\ldots,n-\abs{J}\}$, and $\eta^{\setminus J}\in\{-,+\}^{K^{\setminus J}}$ for the transported sign function.
\end{enumerate}
\end{notation}

\begin{definition}[Compact pasting families]
\label{def:flfam-pasting-families}
Let $n,k\geq0$, let $P$ be a parameter polytope (\lk{definition.11.2.39}{Definition\nobreakspace 11.2.39\null }), and put $B=\DSt{k}\times P$.
For $n=0$, let $\Past^{\geq0}(\FlagR{0}\times B)$ be the one-element set consisting of the row partition $\{B_0,\ldots,B_k\}$ of $B$, and call every $R>0$ an \emph{end radius} of this partition.
For $n\geq1$ and $0\leq r\leq n$, a flagged-stratified family $E$ over $B$ (\lk{definition.13.2.25}{Definition\nobreakspace 13.2.25\null }) of dimension threshold $r$ belongs to $\Past^{\geq r}(\FlagR{n}\times B)$ if it admits an \emph{end radius}, that is, a number $R>0$ such that for all $i\in\{1,\ldots,n\}$ and $\epsilon\in\{-,+\}$ (identifying $\pm$ with $\pm1$), $E$ is invariant under translation in $x_i$ on $\{\epsilon x_i>R\}\times B$.
That is, whenever $(x,b)$ and $(x+te_i,b)$ both lie in $\{\epsilon x_i>R\}\times B$, they belong to the same piece of $E$.
Write $\Past(\FlagR{n}\times B)=\Past^{\geq0}(\FlagR{n}\times B)$; its elements are \emph{compact pasting families} over $B$, and \emph{compact pasting diagrams} when $k=0$ and $P=\{\bullet\}$ (writing $\Past(\FlagR{n})=\Past(\FlagR{n}\times\{\bullet\})$).
\end{definition}

\begin{definition}[Flag-compact partitions]
\label{def:flfam-flag-compact}
For $n\geq1$, a partition $E$ of $\R^n$ is \emph{flag-compact} if there exists a PL flag homeomorphism $h$ of $\R^n$ (\lk{definition.13.2.3}{Definition\nobreakspace 13.2.3\null }) such that $\{h(A):A\in E\}\in\Past(\FlagR{n})$ (\lk{definition.13.6.2}{Definition\nobreakspace 13.6.2\null }).
The unique partition of $\R^0$ is \emph{flag-compact}.
\end{definition}

\begin{definition}[Escape families]
\label{def:flfam-escape-families}
Let $n,k\geq0$, let $P$ be a parameter polytope, and put $B=\DSt{k}\times P$.
For $n=0$, let $\Past^+(\FlagR{0}\times B)$ be the one-element set consisting of the row partition $\{B_0,\ldots,B_k\}$ of $B$.
For $n\geq1$, a flagged-stratified family $E$ over $B$ (\lk{definition.13.2.25}{Definition\nobreakspace 13.2.25\null }) is an \emph{escape family}, written $E\in\Past^+(\FlagR{n}\times B)$, if:
\begin{enumerate}[label=\textup{(\arabic*)}]
  \item\ilb{item:flfam-escape-families-flag-compact-fibres} for every $b\in B$, the fibre $i_b^*E$ along $i_b\colon\R^n\to\R^n\times B$, $x\mapsto(x,b)$ (\lk{definition.13.2.9}{Definition\nobreakspace 13.2.9\null }, agreeing with the component-refined fibre of \lk{definition.11.2.43}{Definition\nobreakspace 11.2.43\null } by \lk{section*.1385}{Lemma\nobreakspace 13.3.3\null \nobreakspace\textup{{\textup  {(v)}}\null }}), is flag-compact (\lk{definition.13.6.3}{Definition\nobreakspace 13.6.3\null });
  \item\ilb{item:flfam-escape-families-rowwise-properness} for every row $S$ of $B$ and every $0\leq d\leq n-1$, the projection
  \[
    (\last_d,\pr_S)\colon E_S^{\leq d}\longrightarrow\R^d\times S
  \]
  (\lk{notation.13.2.1}{Notation\nobreakspace 13.2.1\null }, \lk{notation.13.2.14}{Notation\nobreakspace 13.2.14\null }) is proper.
\end{enumerate}
When $k=0$ and $P=\{\bullet\}$, write $\Past^+(\FlagR{n})=\Past^+(\FlagR{n}\times\{\bullet\})$ for the set of flag-compact pasting diagrams.
\end{definition}

\begin{notation}[Face thresholds]
\label{not:flfam-face-threshold}
For $n\geq1$, $0\leq r\leq n$, and $\varnothing\neq J\subseteq\{1,\ldots,n\}$, write (for the ambient dimension $n$)
\[
  r_J=\max\{r,n-\min J+1\}-\abs{J}.
\]
\end{notation}

\begin{lemma}[Bounds and composition of face thresholds]
\label{lem:flfam-normal-thresholds}
Let $n\geq1$, $0\leq r\leq n$, and $\varnothing\neq J\subseteq\{1,\ldots,n\}$, with $r_J$ as in \lk{notation.13.6.5}{Notation\nobreakspace 13.6.5\null }.
\begin{enumerate}[label=\textup{(\roman*)}]
  \item\ilb{item:flfam-normal-thresholds-bounds-face} One has $0\leq r_J\leq n-\abs{J}$.
  \item\ilb{item:flfam-normal-thresholds-composition-face} For every nonempty $K\subseteq\{1,\ldots,n\}\setminus J$, with $K^{\setminus J}\subseteq\{1,\ldots,n-\abs{J}\}$ as in \lk{section*.1505}{Notation\nobreakspace 13.6.1\null \nobreakspace\textup{{\textup  {(3)}}\null }}, one has $(r_J)_{K^{\setminus J}}=r_{J\cup K}$ (the left-hand side computed in ambient dimension $n-\abs{J}$).
  \item\ilb{item:flfam-normal-thresholds-tail-coordinate-interpretation-face} If $a$ is an integer with $r_J\leq a\leq n-\abs{J}$, then $d=a+\abs{J}\geq\max\{r,n-\min J+1\}$, $J\subseteq\{n-d+1,\ldots,n\}$, and the last $a$ elements of $\{1,\ldots,n\}\setminus J$ together with $J$ form $\{n-d+1,\ldots,n\}$.
  \item\ilb{item:flfam-normal-thresholds-codimension} One has $n-\abs{J}-r_J=\min\{n-r,\min J-1\}$.
\end{enumerate}
\end{lemma}
\begin{proof}[prf:flfam-normal-thresholds]
Put $j=\min J$; then $1\leq\abs{J}\leq n-j+1\leq n$, giving~\lk{section*.1508}{\textup{{\textup  {(i)}}\null }}.
For~\lk{section*.1509}{\textup{{\textup  {(ii)}}\null }}, put $i=\min K$; its image in $K^{\setminus J}$ is $i'=i-\abs{J\cap\{1,\ldots,i-1\}}$, so $(n-\abs{J})-i'+1=n-i+1-\abs{J\cap\{i,\ldots,n\}}$.
If $i<j$, then $J\cap\{i,\ldots,n\}=J$, giving $(r_J)_{K^{\setminus J}}=\max\{r,n-j+1,n-i+1\}-\abs{J}-\abs{K}=r_{J\cup K}$.
If $i>j$, then $J\cap\{1,\ldots,i-1\}\subseteq\{j,\ldots,i-1\}$ gives $\abs{J\cap\{1,\ldots,i-1\}}\leq i-j$, whence $n-i+1-\abs{J\cap\{i,\ldots,n\}}\leq n-j+1-\abs{J}\leq r_J$ and $(r_J)_{K^{\setminus J}}=r_J-\abs{K}=r_{J\cup K}$.
For~\lk{section*.1510}{\textup{{\textup  {(iii)}}\null }}, $a\geq r_J$ gives $d=a+\abs{J}\geq\max\{r,n-j+1\}$, so $n-d+1\leq j=\min J$ and $J\subseteq\{n-d+1,\ldots,n\}$; hence $\{n-d+1,\ldots,n\}\setminus J$ consists of the last $a$ elements of $\{1,\ldots,n\}\setminus J$.
For~\lk{section*.1511}{\textup{{\textup  {(iv)}}\null }}, $n-\abs{J}-r_J=n-\max\{r,n-j+1\}=\min\{n-r,j-1\}$.
\end{proof}

\begin{notation}[The odd compression]
\label{not:flfam-compression}
Write $\varrho\colon\R\xrightarrow{\cong}(-1,1)$ for the odd PL homeomorphism that is affine on $[q,q+1]$ for every $q\in\Z$ and satisfies $\varrho(q)=1-2^{-q}$ for every integer $q\geq0$.
For $n\geq0$, write $\varrho^n\colon\R^n\xrightarrow{\cong}(-1,1)^n$ for its $n$-fold Cartesian power and $\varrho^{-n}=(\varrho^{-1})^{\times n}\colon(-1,1)^n\xrightarrow{\cong}\R^n$ for its inverse.
\end{notation}

\begin{lemma}[End invariance and sampling independence]
\label{lem:flfam-end-invariance}
Let $n\geq1$, $0\leq r\leq n$, $k\geq0$, let $P$ be a parameter polytope, put $B=\DSt{k}\times P$, and let $E\in\Past^{\geq r}(\FlagR{n}\times B)$ have end radius $R>0$ (\lk{definition.13.6.2}{Definition\nobreakspace 13.6.2\null }).
Fix $(J,\epsilon)\in\mathcal F_n$ (\lk{notation.13.6.1}{Notation\nobreakspace 13.6.1\null }), and set $O_J^\epsilon(R)=\{x\in\R^n:\epsilon_j x_j>R\text{ for all }j\in J\}$.
Then for every stratum $S$ of $E$, every $c>R$, and every $(x,b)\in O_J^\epsilon(R)\times B$, we have $(x,b)\in S$ if and only if $(\iota_{J,c}^\epsilon(p_J x),b)\in S$.
Consequently, the component pullback $(\iota_{J,c}^\epsilon\times\id_B)^*E$ (\lk{definition.13.2.9}{Definition\nobreakspace 13.2.9\null }) is independent of $c>R$ and of the choice of end radius $R$.
\end{lemma}
\begin{proof}[prf:flfam-end-invariance]
List $J=\{j_1<\cdots<j_q\}$.
Given $x\in O_J^\epsilon(R)$ and $c>R$, replace the coordinates $x_{j_1},\ldots,x_{j_q}$ successively by $\epsilon_{j_t}c$.
Each step moves along $e_{j_t}$ inside $\{\epsilon_{j_t}x_{j_t}>R\}\times B$, so it preserves stratum membership (\lk{definition.13.6.2}{Definition\nobreakspace 13.6.2\null }).
For every $c,c'>R$ and every stratum $S$ of $E$, it follows that $(\iota_{J,c}^\epsilon\times\id_B)^{-1}(S)=(\iota_{J,c'}^\epsilon\times\id_B)^{-1}(S)$, so $(\iota_{J,c}^\epsilon\times\id_B)^*E$ is independent of $c>R$; comparing two end radii $R,R'$ at $c>\max\{R,R'\}$ shows independence of $R$.
\end{proof}

\begin{definition}[End restrictions]
\label{def:flfam-end-restrictions}
Let $n\geq1$, $0\leq r\leq n$, $k\geq0$, let $P$ be a parameter polytope, put $B=\DSt{k}\times P$, and let $E\in\Past^{\geq r}(\FlagR{n}\times B)$ have end radius $R>0$ (\lk{definition.13.6.2}{Definition\nobreakspace 13.6.2\null }).
For $(J,\epsilon)\in\mathcal F_n$ (\lk{notation.13.6.1}{Notation\nobreakspace 13.6.1\null }), the \emph{end restriction} $E_J^\epsilon$ is the component pullback
\[
  E_J^\epsilon=(\iota_{J,c}^\epsilon\times\id_B)^*E
\]
for every $c>R$ (independent of $c>R$ and of $R$ by \lk{lemma.13.6.8}{Lemma\nobreakspace 13.6.8\null }).
In every spatial dimension $n\geq0$, set $E_\varnothing^{()}=E$.
For $0\leq j<n$ and $\epsilon\in\{-,+\}$, write $\partial_j^\epsilon E=E_{\{j+1\}}^\epsilon$ for the \emph{globular boundary faces} of $E$.
\end{definition}

\begin{lemma}[Ends of compact pasting families]
\label{lem:flfam-native-ends}
Let $n\geq1$, $0\leq r\leq n$, $k\geq0$, let $P$ be a parameter polytope, put $B=\DSt{k}\times P$, and let $E\in\Past^{\geq r}(\FlagR{n}\times B)$ have end radius $R>0$ (\lk{definition.13.6.2}{Definition\nobreakspace 13.6.2\null }).
Fix $(J,\epsilon)\in\mathcal F_n$ (\lk{notation.13.6.1}{Notation\nobreakspace 13.6.1\null }), put $m=n-\abs{J}$ and $j_0=\min J$, and set $O_J^\epsilon(R)=\{x\in\R^n:\epsilon_j x_j>R\text{ for all }j\in J\}$.
\begin{enumerate}[label=\textup{(\roman*)}]
  \item\ilb{item:flfam-native-ends-dimension-bounds-bounded-heads} Every stratum $A$ of $E$ meeting $O_J^\epsilon(R)\times B$ has relative spatial dimension at least $\max\{r,n-j_0+1\}$.
  In particular, every stratum $A$ of $E$ of relative spatial dimension $d$ lies inside $\{x\in\R^n:\abs{x_j}\leq R\text{ for all }1\leq j\leq n-d\}\times B$.
  \item\ilb{item:flfam-native-ends-normal-thresholds} $E_J^\epsilon\in\Past^{\geq r_J}(\FlagR{m}\times B)$ with end radius $R$, where $r_J$ is as in \lk{notation.13.6.5}{Notation\nobreakspace 13.6.5\null } (for $m=0$, $E_J^\epsilon$ is the row partition of $B$).
  \item\ilb{item:flfam-native-ends-commutation-iterated} For every nonempty $K\subseteq\{1,\ldots,n\}\setminus J$ and $\eta\in\{-,+\}^K$, in \lk{section*.1505}{Notation\nobreakspace 13.6.1\null \nobreakspace\textup{{\textup  {(3)}}\null }},
  \[
    (E_J^\epsilon)_{K^{\setminus J}}^{\eta^{\setminus J}}=E_{J\cup K}^{\epsilon\sqcup\eta}.
  \]
\end{enumerate}
\end{lemma}
\begin{proof}[prf:flfam-native-ends]
By \lk{corollary.13.4.44}{Corollary\nobreakspace 13.4.44\null }, $E\in\PLStrat$, and $E_S$ admits a row chart at every point for every row $S$ of $B$.

\emph{Step~1: splitting the end region as $\R^J\times E_J^\epsilon$.}
Let $\lambda\colon\R\xrightarrow{\cong}(R,\infty)$ be given by $\lambda(s)=R+1+s$ for $s\geq0$ and $\lambda(s)=R+1+\varrho(s)$ for $s\leq0$, with $\varrho$ as in \lk{notation.13.6.7}{Notation\nobreakspace 13.6.7\null }.
Let $\Theta\colon\R^J\times\R^m\times B\xrightarrow{\cong}O_J^\epsilon(R)\times B$ be the PL homeomorphism with $p_J(x)=y$ and $x_j=\epsilon_j\lambda(s_j)$ for $j\in J$.
By \lk{lemma.13.6.8}{Lemma\nobreakspace 13.6.8\null }, $\Theta^{-1}(S)=\R^J\times(\iota_{J,R+1}^\epsilon\times\id_B)^{-1}(S)$ for every stratum $S$ of $E$, so \lk{lemma.13.3.3}{Lemma\nobreakspace 13.3.3\null }\lk{section*.1381}{\textup{{\textup  {(i)}}\null }}--\lk{section*.1382}{\textup{{\textup  {(ii)}}\null }} give
\[
  \Theta^*\bigl(E|_{O_J^\epsilon(R)\times B}\bigr)=\R^J\times E_J^\epsilon.
\]
Hence, for every piece $C$ of $E_J^\epsilon$ contained in $(\iota_{J,R+1}^\epsilon\times\id_B)^{-1}(S)$, the set $\Theta(\R^J\times C)$ is an open component of $S\cap(O_J^\epsilon(R)\times B)$ (\lk{section*.1296}{Proposition\nobreakspace 11.2.31\null \nobreakspace\textup{{\textup  {(i)}}\null }}).

\emph{Step~2: Assertion~\lk{section*.1514}{\textup{{\textup  {(i)}}\null }}.}
Let $A$ be a stratum of $E$ over a row $B_\ell$ of relative spatial dimension $a\geq r$, and pick $z=(x,b_0)\in A$ with $x\in O_J^\epsilon(R)$.
By \lk{lemma.13.2.17}{Lemma\nobreakspace 13.2.17\null } and \lk{lemma.11.5.3}{Lemma\nobreakspace 11.5.3\null }, $(\last_a,\pr_B)|_A$ is locally injective around $z$.
For $j\in J$ and small $\abs{t}$, $z+te_j\in A$ by translation invariance; if $j\leq n-a$, then $(\last_a,\pr_B)(z+te_j)=(\last_a,\pr_B)(z)$, a contradiction.
Hence $J\subseteq\{n-a+1,\ldots,n\}$, so $a\geq\max\{r,n-j_0+1\}$.
In particular, if a stratum $A$ of relative spatial dimension $d$ met $\{\abs{x_j}>R\}\times B$ for some $1\leq j\leq n-d$, taking $J=\{j\}$ and $\epsilon_j=\operatorname{sgn}(x_j)$ would give $d\geq n-j+1>d$, a contradiction; hence $A\subseteq\{x\in\R^n:\abs{x_j}\leq R\text{ for all }1\leq j\leq n-d\}\times B$.

\emph{Step~3: Assertion~\lk{section*.1515}{\textup{{\textup  {(ii)}}\null }}.}
By \lk{lemma.11.2.36}{Lemma\nobreakspace 11.2.36\null }, Step~1, \lk{section*.1383}{Lemma\nobreakspace 13.3.3\null \nobreakspace\textup{{\textup  {(iii)}}\null }}, and \lk{lemma.11.3.9}{Lemma\nobreakspace 11.3.9\null }, $E_J^\epsilon\in\PLStrat$ is a substratification of $\R^m\times B$.
By Step~1, a piece of $E_J^\epsilon$ over a stratum of $E$ of relative spatial dimension $b$ has relative spatial dimension $b-\abs{J}$, which is at least $r_J\in[0,m]$ by Step~2 and \lk{section*.1508}{Lemma\nobreakspace 13.6.6\null \nobreakspace\textup{{\textup  {(i)}}\null }}.
Put $\iota=\iota_{J,R+1}^\epsilon\times\id_B$.

Suppose $m=0$.
Every stratum of $E$ meeting $O_J^\epsilon(R)\times S$, for a row $S$ of $B$, has relative spatial dimension $n$ by Step~2, so it is open in $\R^n\times S$.
Hence every piece of $(E_J^\epsilon)_S$ is open in the connected row $S$, and $E_J^\epsilon$ is the row partition of $B$.

Suppose $m\geq1$.
Let $S$ be a row of $B$, let $w=(y,b_0)$ lie in a piece $C$ of $(E_J^\epsilon)_S$ of relative spatial dimension $a$, let $A$ be the stratum of $E$ containing $\iota(w)$, and set $b=a+\abs{J}$.
By \lk{section*.1510}{Lemma\nobreakspace 13.6.6\null \nobreakspace\textup{{\textup  {(iii)}}\null }}, $J\subseteq\{n-b+1,\ldots,n\}$.
Hence $\iota_{J,R+1}^\epsilon$ is the identity on the first $m-a=n-b$ coordinates and satisfies $\last_b\circ\iota_{J,R+1}^\epsilon=\Lambda\circ\last_a$, where the affine injection $\Lambda\colon\R^a\to\R^b$ inserts $\epsilon_j(R+1)$ in position $j-(n-b)$ for every $j\in J$ and preserves the order of the remaining coordinates.
Take a row chart $\varphi\colon V\times\Cone(L)\xrightarrow{\cong}W$ of $E_S$ at $\iota(w)$, of spatial dimension $b$ (\lk{definition.13.2.16}{Definition\nobreakspace 13.2.16\null }, \lk{lemma.13.2.17}{Lemma\nobreakspace 13.2.17\null }), and let $V'$ be the component of $(\Lambda\times\id_S)^{-1}(V)$ containing $(\last_a y,b_0)$.
Substitution along $\Lambda\times\id_S$ gives a cone chart $\psi\colon V'\times\Cone(L)\xrightarrow{\cong}W'$ of $(E_J^\epsilon)_S$ on an open neighbourhood $W'$ of $w$, with $\iota(\psi(v,\nu))=\varphi((\Lambda\times\id_S)(v),\nu)$ (\lk{lemma.11.2.45}{Lemma\nobreakspace 11.2.45\null }, \lk{section*.1381}{Lemma\nobreakspace 13.3.3\null \nobreakspace\textup{{\textup  {(i)}}\null }}).
Since $\varphi(V\times\{0\})=A\cap W$, we obtain $\psi(V'\times\{0\})=\iota^{-1}(A)\cap W'$.
This set is connected and contains $w$, so it equals $C\cap W'$, and $\psi$ is a row chart at $w$.
Hence $E_J^\epsilon$ is a flagged-stratified family of threshold $r_J$ (\lk{corollary.13.4.44}{Corollary\nobreakspace 13.4.44\null }).

Let $1\leq i\leq m$ and $\eta\in\{-,+\}$, and let $i'$ be the $i$th element of $\{1,\ldots,n\}\setminus J$.
A segment parallel to $e_i$ in $\{\eta y_i>R\}\times B$ maps under $\iota$ to a segment parallel to $e_{i'}$ in $\{\eta x_{i'}>R\}\times B$, which lies in one stratum of $E$.
Its endpoints therefore lie in one piece of $E_J^\epsilon$, and $R$ is an end radius of $E_J^\epsilon$.

\emph{Step~4: Assertion~\lk{section*.1516}{\textup{{\textup  {(iii)}}\null }}.}
Since $\iota_{J,R+1}^\epsilon\circ\iota_{K^{\setminus J},R+1}^{\eta^{\setminus J}}=\iota_{J\cup K,R+1}^{\epsilon\sqcup\eta}$, \lk{section*.1381}{Lemma\nobreakspace 13.3.3\null \nobreakspace\textup{{\textup  {(i)}}\null }} gives~\lk{section*.1516}{\textup{{\textup  {(iii)}}\null }}.
\end{proof}

\begin{lemma}[Compact pasting families have finitely many strata]
\label{lem:flfam-finitely-many-strata}
Let $n\geq1$, $0\leq r\leq n$, $k\geq0$, let $P$ be a parameter polytope, put $B=\DSt{k}\times P$, and let $E\in\Past^{\geq r}(\FlagR{n}\times B)$ have end radius $R>0$.
Every stratum of $E$ meets $[-R-1,R+1]^n\times B$, and $E$ has finitely many strata.
\end{lemma}
\begin{proof}[prf:flfam-finitely-many-strata]
Let $S$ be a stratum of $E$ and let $(x,b)\in S$.
Put $J=\{i:\abs{x_i}>R+1\}$ and $\epsilon_i=\operatorname{sgn}(x_i)$ for $i\in J$.
If $J=\varnothing$, then $(x,b)$ already lies in $([-R-1,R+1]^n\times B)\cap S$.
Otherwise, $(J,\epsilon)\in\mathcal F_n$ and \lk{lemma.13.6.8}{Lemma\nobreakspace 13.6.8\null } gives $(\iota_{J,R+1}^\epsilon(p_J x),b)\in([-R-1,R+1]^n\times B)\cap S$.
Since $[-R-1,R+1]^n\times B$ is compact and the strata of $E\in\PLStrat$ (\lk{corollary.13.4.44}{Corollary\nobreakspace 13.4.44\null }) form a locally finite family (\lk{section*.1297}{Proposition\nobreakspace 11.2.31\null \nobreakspace\textup{{\textup  {(ii)}}\null }}), $E$ has finitely many strata.
\end{proof}

\begin{lemma}[End restrictions form a diagram over the signed index sets]
\label{lem:flfam-end-restriction-functor}
Let $n,k\geq0$, $0\leq r\leq n$, let $P$ be a parameter polytope, and put $B=\DSt{k}\times P$.
Assigning to each $(J,\epsilon)\in\mathcal F_n$ (\lk{notation.13.6.1}{Notation\nobreakspace 13.6.1\null }) the set $\Past^{\geq r_J}(\FlagR{n-\abs{J}}\times B)$ (\lk{notation.13.6.5}{Notation\nobreakspace 13.6.5\null }) and to each arrow $(J,\epsilon)\leq(J\cup K,\epsilon\sqcup\eta)$ the end restriction $E'\mapsto(E')_{K^{\setminus J}}^{\eta^{\setminus J}}$ (\lk{definition.13.6.9}{Definition\nobreakspace 13.6.9\null }) defines a functor on $\mathcal F_n$.
When $n=0$, $\mathcal F_0=\varnothing$ and its limit is a singleton; for every $n\geq0$, sending $E\in\Past^{\geq r}(\FlagR{n}\times B)$ to $(E_J^\epsilon)_{(J,\epsilon)\in\mathcal F_n}$ lands in $\lim_{(J,\epsilon)\in\mathcal F_n}\Past^{\geq r_J}(\FlagR{n-\abs{J}}\times B)$.
\end{lemma}
\begin{proof}[prf:flfam-end-restriction-functor]
For $n=0$, $\mathcal F_0=\varnothing$ and the empty limit is a singleton.
Assume $n\geq1$.
For $K=\varnothing$ the transition map is the identity (\lk{definition.13.6.9}{Definition\nobreakspace 13.6.9\null }).
For $K\neq\varnothing$ it takes values in $\Past^{\geq r_{J\cup K}}(\FlagR{n-\abs{J\cup K}}\times B)$ by \lk{section*.1515}{Lemma\nobreakspace 13.6.10\null \nobreakspace\textup{{\textup  {(ii)}}\null }} and \lk{section*.1509}{Lemma\nobreakspace 13.6.6\null \nobreakspace\textup{{\textup  {(ii)}}\null }}.
By \lk{section*.1516}{Lemma\nobreakspace 13.6.10\null \nobreakspace\textup{{\textup  {(iii)}}\null }}, composites of nonidentity arrows are respected and the tuple $(E_J^\epsilon)_{(J,\epsilon)\in\mathcal F_n}$ is compatible.
\end{proof}

\begin{definition}[Boundary profiles]
\label{def:flfam-boundary-profiles}
Let $n,k\geq0$, $0\leq r\leq n$, let $P$ be a parameter polytope, and put $B=\DSt{k}\times P$.
Define the set of \emph{boundary profiles} as the limit of the diagram of \lk{lemma.13.6.12}{Lemma\nobreakspace 13.6.12\null },
\[
  \partial\Past^{\geq r}(\FlagR{n}\times B)
  =\lim_{(J,\epsilon)\in\mathcal F_n}\Past^{\geq r_J}(\FlagR{n-\abs{J}}\times B),
\]
put $\partial\Past(\FlagR{n}\times B)=\partial\Past^{\geq0}(\FlagR{n}\times B)$, and write $\partial\colon\Past^{\geq r}(\FlagR{n}\times B)\to\partial\Past^{\geq r}(\FlagR{n}\times B)$ for the end-restriction map $E\mapsto(E_J^\epsilon)_{(J,\epsilon)\in\mathcal F_n}$.
\end{definition}

\begin{lemma}[Products of compact pasting families with $\R$]
\label{lem:flfam-native-products}
Let $n,k\geq0$, $0\leq r\leq n$, let $P$ be a parameter polytope, put $B=\DSt{k}\times P$, and let $E\in\Past^{\geq r}(\FlagR{n}\times B)$ have end radius $R>0$ (\lk{definition.13.6.2}{Definition\nobreakspace 13.6.2\null }).
Then $E\times\R=\{\{(x,x_{n+1},b):(x,b)\in A,\ x_{n+1}\in\R\}:A\in E\}$ belongs to $\Past^{\geq r+1}(\FlagR{n+1}\times B)$ with end radius $R$.
\end{lemma}
\begin{proof}[prf:flfam-native-products]
By \lk{corollary.13.4.44}{Corollary\nobreakspace 13.4.44\null } and \lk{lemma.11.2.37}{Lemma\nobreakspace 11.2.37\null }, $E\times\R\in\PLStrat$ is a substratification of $\R^{n+1}\times B$ whose strata have relative spatial dimension at least $r+1$.
When $n=0$, $E\times\R=B\times\R$ has a row chart of spatial dimension $1$ with empty link at every point.
For $n\geq1$, $(E\times\R)_S^{\geq d}=E_S^{\geq d-1}\times\R$ is open for $d\geq1$, and crossing trivializations of $E_S^{\geq d-1}$ (or $E_S$ at $d=0$, \lk{section*.1471}{Proposition\nobreakspace 13.4.48\null \nobreakspace\textup{{\textup  {(i)}}\null }}, \lk{lemma.11.2.19}{Lemma\nobreakspace 11.2.19\null }) with $\id_\R$ shows that $E\times\R$ is a flagged-stratified family of threshold $r+1$ (\lk{proposition.13.4.48}{Proposition\nobreakspace 13.4.48\null }).
Translation invariance holds for $i\leq n$ on $\{\epsilon x_i>R\}\times B$ from $E$ and everywhere in $x_{n+1}$.
\end{proof}

\section{Geometric globes and codimension conventions}\label{sec:flfam-globes}

We fix the codimension and skeleton conventions for compact pasting diagrams and verify that the geometric globes $\GlobeR{j}{n}$ are compact pasting diagrams (\lk{proposition.13.7.4}{Proposition\nobreakspace 13.7.4\null }).
The section ends with a comparison with manifold diagrams (\lk{remark.13.7.7}{Remark\nobreakspace 13.7.7\null }, \lk{proposition.13.7.9}{Proposition\nobreakspace 13.7.9\null }).

\begin{convention}[Cells and codimension]
\label{conv:flfam-codimension}
Let $n\geq0$ and $Y\in\Past(\FlagR{n})$ (\lk{definition.13.6.2}{Definition\nobreakspace 13.6.2\null }).
A \emph{$c$-cell} of $Y$ ($0\leq c\leq n$) is a stratum of codimension $c$, that is, of dimension $n-c$.
When $1\leq c\leq n$, its $(c-1)$-dimensional source and target directions are the negative and positive $x_c$-directions, recorded on the boundary by the globular boundary faces $\partial_{c-1}^- Y=Y_{\{c\}}^-$ and $\partial_{c-1}^+ Y=Y_{\{c\}}^+$ (\lk{definition.13.6.9}{Definition\nobreakspace 13.6.9\null }).
\end{convention}

\begin{notation}[Strata and skeleta of a given codimension]
\label{not:flfam-skeleta}
Let $n\geq0$ and $Y\in\Past(\FlagR{n})$ (\lk{definition.13.6.2}{Definition\nobreakspace 13.6.2\null }).
For $0\leq c\leq n$, write $\Str^c(Y)$ for the union of the strata of $Y$ of codimension $c$ (dimension $n-c$, \lk{convention.13.7.1}{Convention\nobreakspace 13.7.1\null }).
For $-1\leq d\leq n$, write $\Sk_d(Y)=Y^{\leq d}=\bigcup_{c=n-d}^n\Str^c(Y)$ for the \emph{$d$-skeleton} of $Y$ (\lk{notation.13.2.14}{Notation\nobreakspace 13.2.14\null } at $k=0$ and $P=\{\bullet\}$), with $\Sk_d(Y)=\varnothing$ for $d<0$.
\end{notation}

By \lk{lemma.13.4.46}{Lemma\nobreakspace 13.4.46\null } and \lk{lemma.13.6.11}{Lemma\nobreakspace 13.6.11\null }, $\Sk_d(Y)$ is closed in $\R^n$ for every $d$, and $Y$ has finitely many strata (in particular, $\Sk_0(Y)=\Str^n(Y)$ is finite).

\begin{definition}[Geometric globes]
\label{def:flfam-globes}
For $0\leq j\leq n$, the \emph{geometric $j$-globe} $\GlobeR{j}{n}$ is the stratification of $\R^n$ with strata
\begin{equations*}[c]
  S_{a,\epsilon}=\bigl\{x\in\R^n:x_1=\cdots=x_{a-1}=0,\ \epsilon x_a>0\bigr\}
  \qquad(1\leq a\leq j,\ \epsilon\in\{-,+\}),\\
  S_j=\bigl\{x\in\R^n:x_1=\cdots=x_j=0\bigr\}.
\end{equations*}
\end{definition}

\begin{proposition}[Geometric globes are compact pasting diagrams]
\label{prop:flfam-globes}
Let $0\leq j\leq n$.
\begin{enumerate}[label=\textup{(\roman*)}]
  \item\ilb{item:flfam-globes-geometric-identity-extensions} $\GlobeR{j}{n}\in\Past(\FlagR{n})$, every $R>0$ is an end radius, and $\GlobeR{j}{n}=\GlobeR{j}{j}\times\R^{n-j}$, the product taken in the last $n-j$ coordinates.
  \item\ilb{item:flfam-globes-signed-faces-geometric} For every $0\leq i<n$ and $\epsilon\in\{-,+\}$, $\partial_i^\epsilon\GlobeR{j}{n}=\GlobeR{\min(i,j)}{i}\times\R^{n-1-i}$.
  \item\ilb{item:flfam-globes-homogeneous-cone-structure-top-globe} $\GlobeR{n}{n}$ is invariant under the dilations $x\mapsto\lambda x$ ($\lambda>0$), its only $0$-dimensional stratum is $\{0\}$, and it is the homogeneous cone on its intersection with $\{\norm{x}_\infty=1\}$, a PL $(n-1)$-sphere stratified by the index and sign of the first nonzero coordinate.
\end{enumerate}
\end{proposition}
\begin{proof}[prf:flfam-globes]
Because the defining conditions of \lk{definition.13.7.3}{Definition\nobreakspace 13.7.3\null } involve only $(x_1,\ldots,x_j)$, we have $\GlobeR{j}{n}=\GlobeR{j}{j}\times\R^{n-j}$ as partitions of $\R^n$.

We first prove by induction on $j\geq0$ that $\GlobeR{j}{j}\in\Past(\FlagR{j})$ with every $R>0$ an end radius, and that $\GlobeR{j}{j}$ satisfies~\lk{section*.1523}{\textup{{\textup  {(iii)}}\null }} (with $n=j$).
For $j=0$, $\GlobeR{0}{0}=\R^0=\Cone(\varnothing)\in\Past(\FlagR{0})$ (\lk{definition.11.1.28}{Definition\nobreakspace 11.1.28\null }, \lk{definition.11.2.26}{Definition\nobreakspace 11.2.26\null }, \lk{definition.13.6.2}{Definition\nobreakspace 13.6.2\null }), and $\{\norm{x}_\infty=1\}=\varnothing=S^{-1}$ (\lk{convention.11.1.34}{Convention\nobreakspace 11.1.34\null }).
Assume $j\geq1$ and the claim holds for all $0\leq r<j$.
The closed orthants of $\R^j$ and their faces form a finite fan.
Label each relative face interior by its first nonzero coordinate index $a$ and its sign $\epsilon$, and label the origin separately.
Each sign locus $S_{a,\epsilon}$ is an open half-space in the coordinate subspace $x_1=\cdots=x_{a-1}=0$.

Fix $x\in\R^j\setminus\{0\}$, let $a\in\{1,\ldots,j\}$ be the least index with $x_a\neq0$, put $\epsilon=\operatorname{sgn}(x_a)$, and set $O_x=\R^{a-1}\times\{\epsilon x_a>0\}\times\R^{j-a}$.
For every $w\in O_x$, $\epsilon w_a>0$ forces $w\in S_{a,\epsilon}$ if $(w_1,\ldots,w_{a-1})=0$ and preserves the first nonzero coordinate of $(w_1,\ldots,w_{a-1})$ otherwise, giving
\[
  \GlobeR{j}{j}\big|_{O_x}=\GlobeR{a-1}{a-1}\times V,
  \qquad
  V=\{\epsilon x_a>0\}\times\R^{j-a}\simeq_{\PL}\R^{j-a+1}.
\]
By induction, $\GlobeR{a-1}{a-1}=\Cone(L_{a-1})\in\PLStrat$ for a compact conically-PL link $L_{a-1}$, so \lk{lemma.11.2.37}{Lemma\nobreakspace 11.2.37\null } and \lk{definition.11.2.26}{Definition\nobreakspace 11.2.26\null } supply both a basic conical chart at $x$ and a row chart at $x$ of spatial dimension $j-a+1$ over $V$, with zero section $S_{a,\epsilon}$ (\lk{definition.13.2.16}{Definition\nobreakspace 13.2.16\null }, with $S=\{\bullet\}$).
Apply \lk{lemma.11.3.13}{Lemma\nobreakspace 11.3.13\null } with $d=0$ and $\rho(x)=\norm{x}_\infty$.
It identifies the globe with the cone on the compact conically-PL link $L_j$ on $\{\norm{x}_\infty=1\}$, with the indicated sign labels, so $\GlobeR{j}{j}\in\PLStrat$ (\lk{lemma.11.2.38}{Lemma\nobreakspace 11.2.38\null }).
The underlying polyhedron $\partial[-1,1]^j$ of $L_j$ is a PL $(j-1)$-sphere by \lk{corollary.11.1.37}{Corollary\nobreakspace 11.1.37\null }.
Every $S_{a,\epsilon}$ has dimension $j-a+1\geq1$, so $\{0\}$ is the sole $0$-stratum, establishing~\lk{section*.1523}{\textup{{\textup  {(iii)}}\null }} for $\GlobeR{j}{j}$.
Since $\GlobeR{j}{j}=\Cone(L_j)$ is also a row chart at $0\in S_j$ of spatial dimension $0$, $\GlobeR{j}{j}$ is flagged-stratified by \lk{corollary.13.4.44}{Corollary\nobreakspace 13.4.44\null }.
For every $R>0$, $1\leq i\leq j$, $\epsilon\in\{-,+\}$, and $(x,x+te_i)$ in $\{\epsilon x_i>R\}$, $x_i$ and $x_i+t$ share sign $\epsilon$ while all other coordinates are unchanged, so the first nonzero coordinate keeps its index and sign; thus $\GlobeR{j}{j}\in\Past(\FlagR{j})$ with every $R>0$ an end radius (\lk{definition.13.6.2}{Definition\nobreakspace 13.6.2\null }).

Iterating \lk{lemma.13.6.14}{Lemma\nobreakspace 13.6.14\null } $n-j$ times places $\GlobeR{j}{n}=\GlobeR{j}{j}\times\R^{n-j}\in\Past(\FlagR{n})$ with every $R>0$ an end radius, proving~\lk{section*.1521}{\textup{{\textup  {(i)}}\null }}.
For~\lk{section*.1522}{\textup{{\textup  {(ii)}}\null }}, fix $0\leq i<n$, $\epsilon\in\{-,+\}$, and $R>0$, and slice $\GlobeR{j}{n}$ at $x_{i+1}=\epsilon(R+1)$ (\lk{definition.13.6.9}{Definition\nobreakspace 13.6.9\null }).
If $i<j$, $(x_1,\ldots,x_i,\epsilon(R+1),x_{i+2},\ldots,x_n)$ lies in $S_{a,\eta}$ ($1\leq a\leq i$) when $(x_1,\ldots,x_i)\neq0$ has first nonzero coordinate $x_a$ of sign $\eta$, and in $S_{i+1,\epsilon}$ when $(x_1,\ldots,x_i)=0$, giving $\partial_i^\epsilon\GlobeR{j}{n}=\GlobeR{i}{n-1}=\GlobeR{i}{i}\times\R^{n-1-i}$.
If $i\geq j$, $x_{i+1}$ does not enter $(x_1,\ldots,x_j)$, giving $\partial_i^\epsilon\GlobeR{j}{n}=\GlobeR{j}{n-1}=\GlobeR{j}{i}\times\R^{n-1-i}$.
In both cases $\partial_i^\epsilon\GlobeR{j}{n}=\GlobeR{\min(i,j)}{i}\times\R^{n-1-i}$.
\end{proof}

\begin{remark}[Cells of the geometric globes]
\label{rem:flfam-globe-cells}
The strata of $\GlobeR{j}{n}$ (\lk{definition.13.7.3}{Definition\nobreakspace 13.7.3\null }) are the fibres of the map that sends $x$ to $(a,\operatorname{sgn}x_a)$, where $a\leq j$ is the least index with $x_a\neq0$, and to $0$ when $x_1=\cdots=x_j=0$.
Since $S_{a,\epsilon}$ is open in the linear subspace $\{x_1=\cdots=x_{a-1}=0\}$, it has codimension $a-1$, and it is the source ($\epsilon=-$) or target ($\epsilon=+$) $(a-1)$-cell in the sense of \lk{convention.13.7.1}{Convention\nobreakspace 13.7.1\null }.
The stratum $S_j$ has codimension $j$ and is the $j$-cell.
\end{remark}

\begin{remark}[The flag condition excludes folds]
\label{rem:flfam-no-duals}
For every $n\geq0$, every compact pasting diagram $Y\in\Past(\FlagR{n})$, and every $0\leq c\leq n$, the projection $\last_{n-c}\colon\R^n\to\R^{n-c}$ restricts to a local PL homeomorphism on every codimension-$c$ stratum of $Y$: this holds for $n=0$ (where $\last_0=\id_{\R^0}$) and by \lk{lemma.13.2.17}{Lemma\nobreakspace 13.2.17\null } and \lk{corollary.13.4.44}{Corollary\nobreakspace 13.4.44\null } for $n\geq1$.
In particular, no stratum can fold over its trailing coordinates.
Thus a single wire of a plane diagram is never a cup or a cap, the shapes that represent the unit and counit of a duality in string diagrams: a wire can turn only at a point stratum, which is a $2$-cell of its own.
\end{remark}

\begin{remark}[Framed maps, manifold diagrams, and progressive diagrams]
\label{rem:flfam-literature-comparison}
The manifold diagrams of Dorn--Douglas \cite{DD22} and Heidemann \cite{Hei24} are also stratifications constrained by the coordinate projections of $\R^n$.
Dorn and Douglas project onto leading coordinates, and Heidemann projects onto trailing coordinates, as we do (\cite[{Projection maps}]{Hei24}).
After reversing the order of the spatial coordinates, the map on each fibre of a PL flag homeomorphism over $B$ (\lk{definition.13.2.3}{Definition\nobreakspace 13.2.3\null }) is a framed homeomorphism in the sense of Dorn--Douglas (\cite[{Framed maps}]{DD21}).
Their framed homeomorphisms may also reverse the orientation of a coordinate.

In the plane, and up to the order of the coordinates, all three kinds of diagrams require the projection to the last coordinate to be a local homeomorphism on every $1$-dimensional stratum (\lk{remark.13.7.6}{Remark\nobreakspace 13.7.6\null }).
A local homeomorphism from a connected $1$-manifold to $\R$ is injective, so this is also the condition that Joyal and Street impose on the edges of a progressive plane diagram (\cite[{Chapter~1, \S3, Definition~1.1(ii), p.~63}]{JS91}).
Compact pasting diagrams satisfy two further conditions: this projection is PL, and the ends are invariant under translation (\lk{definition.13.6.2}{Definition\nobreakspace 13.6.2\null }).

From dimension $3$ on, the local models differ.
Open-skeleton submersion requires $\last_d$ to be a local product only on the union of the strata of dimension at least $d$ (\lk{definition.13.2.19}{Definition\nobreakspace 13.2.19\null }).
Framed conical charts (\cite[{Framed conical stratifications}]{DD22}) and framed product charts (\cite[{Framed submersions}]{Hei24}, \cite[{Manifold diagram bundles}]{Hei24}) preserve coincidences of trailing coordinates near every point.
Trimble's sliding crossing (\cite[{Example~4.2.3.1}]{Hei24}) shows the difference: two strands in $\R^3$ end at a common vertex, and the crossing of their projections slides into the vertex and disappears.
By \lk{proposition.13.7.9}{Proposition\nobreakspace 13.7.9\null }, this deformation, realized by a PL shear, is a path in $\PastR{3}_0$ (\lk{definition.13.9.5}{Definition\nobreakspace 13.9.5\null }) without a framed product chart at the vertex.
With the deformation parameter as a fourth spatial coordinate, it becomes a compact pasting diagram in $\Past(\FlagR{4})$ without a framed conical chart there.
\end{remark}

\begin{construction}[A crossing that slides into a vertex]
\label{con:flfam-sliding-crossing}
For $(t,s)\in\R^2$, put
\[
  u=\min\{2,\max\{0,-t\}\},
  \qquad
  v=\min\{1,\max\{0,s\}\},
  \qquad
  h=u-\min\{2u,v\}.
\]
Let $Y$ be the partition of $\R^4$, with coordinates $(x,y,t,s)$, into the sets
\[
  C=\{(0,0,0,s):s\in\R\},
  \qquad
  A_\sigma=\{(\sigma u,\sigma h,t,s):t<0,\ s\in\R\}\quad(\sigma\in\{-1,1\}),
\]
and the complement of $C\cup A_{-1}\cup A_1$.
Let $E$ be the restriction of $Y$ to $\R^3\times[0,1]$, with spatial coordinates $(x,y,t)$ and parameter $s\in[0,1]$.
\end{construction}

\begin{proposition}[The sliding crossing]
\label{prop:flfam-sliding-crossing}
Let $Y$ and $E$ be as in \lk{construction.13.7.8}{Construction\nobreakspace 13.7.8\null }.
\begin{enumerate}[label=\textup{(\roman*)}]
  \item\ilb{item:flfam-sliding-crossing-families} $E\in\Past(\FlagR{3}\times[0,1])$ and $Y\in\Past(\FlagR{4})$.
  \item\ilb{item:flfam-sliding-crossing-product} Let $D\subseteq\R^3$ and $0<\varepsilon\leq1$, and let $F\colon D\times[0,\varepsilon)\to\R^3\times[0,1]$, $F(p,s)=(F_s(p),s)$, be a homeomorphism onto an open neighbourhood of $(0,0)$ that maps every $\{p\}\times[0,\varepsilon)$ into a single piece of $E$.
  Then there are $p,q\in D$, $s\in[0,\varepsilon)$, and $1\leq d\leq2$ with $\last_d p=\last_d q$ and $\last_d F_s(p)\neq\last_d F_s(q)$.
  \item\ilb{item:flfam-sliding-crossing-conical} After reversal of the coordinates and the compression $\varrho^4\colon\R^4\xrightarrow{\cong}(-1,1)^4$ (\lk{notation.13.6.7}{Notation\nobreakspace 13.6.7\null }), $Y$ is not framed conical at the origin in the sense of Dorn--Douglas (\cite[{Framed conical stratifications}]{DD22}).
\end{enumerate}
\end{proposition}
\begin{proof}[prf:flfam-sliding-crossing]
\emph{Assertion~\lk{section*.1525}{\textup{{\textup  {(i)}}\null }}.}
Let $N$ be the partition of $\R^3$ into the origin, the two strands $N_\sigma=\{(\sigma u,\sigma u,t):t<0\}$, and their complement, which is open, dense, and connected because it omits at most two points of each plane on which $t$ is constant.
A triangulation of $\R^3$ that contains the closed subpolyhedra $\{0\}$ and $N_\sigma\cup\{0\}$ as subcomplexes (\lk{section*.1240}{Lemma\nobreakspace 11.1.13\null \nobreakspace\textup{{\textup  {(i)}}\null }}) is compatible with $N$.
The partition $N$ has a row chart over a point at every point of $\R^3$ (\lk{definition.13.2.16}{Definition\nobreakspace 13.2.16\null }):
\begin{enumerate}[label=\textup{(\alph*)}]
  \item on the complement, an open box of spatial dimension $3$;
  \item at a point of $N_\sigma$, the map $(a,b,t)\mapsto(a+\sigma u,b+\sigma u,t)$ on the product of a small square, stratified by its centre, with a $t$-interval, of spatial dimension $1$;
  \item at the origin, the cone on the section of $N$ by $\{\norm{\cdot}_\infty=1\}$, of spatial dimension $0$, because $N$ is homogeneous for $\abs{t}<2$ and the section is a compact object of $\PLStrat$ by the first two cases and \lk{section*.1318}{Lemma\nobreakspace 11.3.13\null \nobreakspace\textup{{\textup  {(i)}}\null }}.
\end{enumerate}
Hence $N\in\PLStrat$ (\lk{lemma.13.2.20}{Lemma\nobreakspace 13.2.20\null }).

Let $I$ be $\R$ or $[0,1]$.
Then $N\times I\in\PLStrat$ (\lk{lemma.11.2.37}{Lemma\nobreakspace 11.2.37\null }), and the products of the charts above with $\id_I$ are row charts of $N\times I$, where $s\in I$ is the last spatial coordinate if $I=\R$ and the parameter if $I=[0,1]$.
The PL homeomorphism
\[
  H\colon\R^3\times I\xrightarrow{\;\cong\;}\R^3\times I,
  \qquad
  H(x,y,t,s)=\bigl(x,\,y-\max\{-v,\min\{2x,v\}\},\,t,\,s\bigr),
\]
fixes $\{0\}\times I$ and maps $N_\sigma\times I$ onto $A_\sigma\cap(\R^3\times I)$, because the term subtracted at $x=\sigma u$ is $\sigma\min\{2u,v\}$.
Thus $H$ carries $N\times I$ to $Y$ if $I=\R$ and to $E$ if $I=[0,1]$, and both partitions belong to $\PLStrat$ (\lk{section*.1383}{Lemma\nobreakspace 13.3.3\null \nobreakspace\textup{{\textup  {(iii)}}\null }}).
Since $H$ preserves $(t,s)$, it carries the row charts at points of $\{0\}\times I$ and $N_\sigma\times I$ to row charts, and the remaining piece is open.
By \lk{corollary.13.4.44}{Corollary\nobreakspace 13.4.44\null }, $Y$ and $E$ are flagged-stratified.
They have end radius $2$: the sets $C$ and $A_\sigma$ lie in $\{\abs{x},\abs{y}\leq2\}$ and do not meet $\{t>2\}$, $u$ is constant for $t<-2$, and $v$ is constant on $\{s>2\}$ and on $\{s<-2\}$.

\emph{Assertion~\lk{section*.1526}{\textup{{\textup  {(ii)}}\null }}.}
Suppose that $\last_d p=\last_d q$ implies $\last_d F_s(p)=\last_d F_s(q)$ for all $p,q\in D$, $s\in[0,\varepsilon)$, and $d\leq2$.
We first show that $F_s$ also reflects these coincidences on every open box $Q\subseteq F_s(D)$: with $G=F_s^{-1}|_Q$, for $0\leq d\leq2$ the value $\last_d G(q)$ depends only on $\last_d q$.
This is trivial for $d=0$.
Assume it for some $d\leq1$, fix the last $d$ coordinates $c$ of a point of $Q$, write the points of $Q$ over $c$ as $(a,b,c)$ with $b\in\R$, and let $g(a,b)$ be the coordinate of $G(a,b,c)$ that precedes the last $d$.
If $g(a,b)=g(a',b')$, then $G(a,b,c)$ and $G(a',b',c)$ have the same last $d+1$ coordinates, and applying $F_s$ gives $b=b'$.
Hence the intervals $J_b=\{g(a,b)\}_a$ are pairwise disjoint.
If $g(a_0,b)<\xi<g(a_1,b)$ for some $a_0$, $a_1$, and $\xi\in\R$, then $g(a_0,b')<\xi<g(a_1,b')$ for every $b'$ near $b$, so $\xi\in J_{b'}$ for all these $b'$, a contradiction.
Hence $g(a,b)$ does not depend on $a$, which is the claim for $d+1$.

Choose an open box $Q\ni0$ in $\R^3$ and $0<\varepsilon'\leq\varepsilon$ such that $Q\times[0,\varepsilon')$ lies in the image of $F$.
For small $s\in(0,\varepsilon')$, the points $q_\sigma=(\sigma s,0,-s)$ lie in $Q$, and $(q_\sigma,s)\in A_\sigma$ because $u=v=s$ and $h=0$ at $t=-s$.
Since $\last_2q_{-1}=\last_2q_1$, the distinct points $p_\sigma=F_s^{-1}(q_\sigma)$ satisfy $\last_2p_{-1}=\last_2p_1$, so $F_0(p_{-1})$ and $F_0(p_1)$ have the same last two coordinates.
But $(F_0(p_\sigma),0)\in A_\sigma$, and at $s=0$ the points of $A_\sigma$ are $(\sigma u,\sigma u,t,0)$ with $u>0$, so the second coordinates of $F_0(p_{-1})$ and $F_0(p_1)$ have opposite signs, a contradiction.

\emph{Assertion~\lk{section*.1527}{\textup{{\textup  {(iii)}}\null }}.}
Reversal and compression identify coincidences of trailing coordinates in $\R^4$ with coincidences of leading coordinates in $(-1,1)^4$.
A framed conical chart at the origin would therefore give, near its centre, an open embedding $\Phi\colon D\times V\to\R^4$ of a product of open boxes $D\subseteq\R^{4-k}$ and $V\subseteq\R^k$ that preserves coincidences of trailing coordinates (\cite[{$n$-Framed space}]{DD22}), maps every $\{p\}\times V$ into a single piece of $Y$, and maps $\{0\}\times V$ onto an open subset of $C$ containing the origin.
Hence $k=\dim C=1$, and the last coordinate of $\Phi(p,\alpha)$ is $g(\alpha)$ for an injective continuous function $g$ on $V$.
After reparametrizing $V$ by $g$ and shrinking it, $\Phi(p,s)=(F_s(p),s)$ for $p\in D$ and $\abs{s}<\varepsilon$, with $\varepsilon\leq1$.
If $\last_dp=\last_dq$, then $(p,s)$ and $(q,s)$ have the same last $d+1$ coordinates, hence $\last_dF_s(p)=\last_dF_s(q)$.
The restriction of $\Phi$ to $0\leq s<\varepsilon$ contradicts~\lk{section*.1526}{\textup{{\textup  {(ii)}}\null }}.
\end{proof}

\section{Normal families and the normal model}\label{sec:flfam-normal-model}

For $n\geq1$, normal families over $B=\DSt{k}\times P$ are the substratifications of $D^n\times B$ with uniform facet collars and flagged-stratified restriction to the open cube (\lk{definition.13.8.7}{Definition\nobreakspace 13.8.7\null }).
The interior map $\operatorname{int}\colon\Norm_{n,k}^{\geq r}(P)\xrightarrow{\cong}\Past^{\geq r}(\FlagR{n}\times B)$ is a bijection that matches collar profiles with end restrictions (\lk{theorem.13.8.11}{Theorem\nobreakspace 13.8.11\null }, \lk{proposition.13.8.13}{Proposition\nobreakspace 13.8.13\null }).

\begin{notation}[Cube faces, collar insertions, and corner neighbourhoods]
\label{not:flfam-cube-collars}
Equip the closed cube $D^n=[-1,1]^n$ ($D^0=\{0\}$) with its cubical face stratification into the open faces
\[
  \mathring D^n_{J,\epsilon}=\bigl\{u\in D^n:u_i=\epsilon_i\ (i\in J),\ \abs{u_i}<1\ (i\notin J)\bigr\}
  \qquad\bigl(J\subseteq\{1,\ldots,n\},\ \epsilon\in\{-,+\}^J\bigr),
\]
identifying $\pm$ with $\pm1$; write $\mathring D^n_\varnothing=\mathring D^n=(-1,1)^n$ (so $D^1$ is stratified into $\{-1\}$, $(-1,1)$, and $\{+1\}$).
For $0<\delta<1$, write $[0,\delta)_{\mathrm{st}}$ for $[0,\delta)$ stratified into $\{0\}$ and $(0,\delta)$.
In a product $F\times[0,\delta)_{\mathrm{st}}^J$ with a partition $F$ of $D^m\times B$, the collar coordinates are written before the coordinate of $B$.
For $n\geq1$, $(J,\epsilon)\in\mathcal F_n$ (\lk{notation.13.6.1}{Notation\nobreakspace 13.6.1\null }), and $0<\delta<1$, write
\[
  \kappa_J^\epsilon\colon D^{n-\abs{J}}\times[0,\delta)^J\longrightarrow D^n,
  \qquad
  W_J^\epsilon(\delta)=\{u\in D^n:\epsilon_j u_j>1-\delta\text{ for all }j\in J\},
\]
for the \emph{collar insertion}, which sets $u_j=\epsilon_j(1-w_j)$ for $j\in J$ and preserves the remaining coordinates, and write $\zeta_J^\epsilon\colon D^{n-\abs{J}}\to D^n$, $\zeta_J^\epsilon(y)=\kappa_J^\epsilon(y,0)$, for the \emph{face insertion}.
For a partition $F$ of $D^n\times B$, call $F^\circ=F|_{\mathring D^n\times B}$ the \emph{restriction of $F$ to the open cube}.
For $n\geq1$, $(J,\epsilon)\in\mathcal F_n$, $\eta\in(0,1)$, and an open interval $I\subseteq(1-\eta,1+\eta)$, define the \emph{corner neighbourhood} $U_J^\epsilon(I,\eta)$, and the boundary trace $U_J^\epsilon(\partial,\eta)$ of the one for the full interval, by
\begin{equations*}[rCl]
  U_J^\epsilon(I,\eta)
  &=&\bigl\{x\in\R^n:\norm{x}_\infty\in I,\ \epsilon_j x_j\in(1-\eta,1+\eta)\ (j\in J),\ \abs{x_\ell}<1\ (\ell\notin J)\bigr\},\\
  U_J^\epsilon(\partial,\eta)
  &=&U_J^\epsilon\bigl((1-\eta,1+\eta),\eta\bigr)\cap\partial D^n
   =\bigl\{x\in\partial D^n:\epsilon_j x_j>1-\eta\ (j\in J),\ \abs{x_\ell}<1\ (\ell\notin J)\bigr\}.
\end{equations*}
\end{notation}

\begin{lemma}[Collar coordinates]
\label{lem:flfam-collar-insertions}
Let $n\geq1$, $(J,\epsilon)\in\mathcal F_n$, and $0<\delta<1$.
\begin{enumerate}[label=\textup{(\roman*)}]
  \item\ilb{item:flfam-collar-insertions-stratified-half-open-interval} $[0,\delta)_{\mathrm{st}}\in\PLStrat$.
  \item\ilb{item:flfam-collar-insertions-affine-insertion-coordinates} The collar insertion $\kappa_J^\epsilon\colon D^{n-\abs{J}}\times[0,\delta)^J\to W_J^\epsilon(\delta)$ (\lk{notation.13.8.1}{Notation\nobreakspace 13.8.1\null }) is an affine PL isomorphism.
\end{enumerate}
\end{lemma}
\begin{proof}[prf:flfam-collar-insertions]
For~\lk{section*.1529}{\textup{{\textup  {(i)}}\null }}, $[0,\delta)_{\mathrm{st}}$ is the restriction of the face-stratified orthant $[0,\infty)^{\{1\}}$ (\lk{definition.11.4.6}{Definition\nobreakspace 11.4.6\null }) to the open subset $[0,\delta)$, so it lies in $\PLStrat$ by \lk{section*.1325}{Lemma\nobreakspace 11.4.8\null \nobreakspace\textup{{\textup  {(i)}}\null }} and \lk{lemma.11.2.36}{Lemma\nobreakspace 11.2.36\null }.
For~\lk{section*.1530}{\textup{{\textup  {(ii)}}\null }}, for $w\in[0,\delta)^J$ and $j\in J$ we have $\epsilon_j\kappa_J^\epsilon(y,w)_j=1-w_j\in(1-\delta,1]$, so $\kappa_J^\epsilon$ maps into $W_J^\epsilon(\delta)$.
The affine map $u\mapsto(p_Ju,(1-\epsilon_ju_j)_{j\in J})$ sends $W_J^\epsilon(\delta)$ into $D^{n-\abs{J}}\times[0,\delta)^J$ and is inverse to $\kappa_J^\epsilon$.
\end{proof}

\begin{lemma}[The odd compression is monotone]
\label{lem:flfam-compression}
The inverse $\varrho^{-1}\colon(-1,1)\xrightarrow{\cong}\R$ of the odd compression (\lk{notation.13.6.7}{Notation\nobreakspace 13.6.7\null }) is affine on every $[\varrho(m),\varrho(m+1)]$ ($m\in\Z$).
For every $x\in\R$, $R\geq0$, and $\epsilon\in\{-,+\}$, one has $\epsilon x>R$ if and only if $\epsilon\varrho(x)>\varrho(R)$.
\end{lemma}
\begin{proof}[prf:flfam-compression]
For every integer $q\geq0$, $\varrho(q+1)-\varrho(q)=2^{-q-1}>0$, so $\varrho$ has positive slope on $[q,q+1]$, and by oddness on every $[q,q+1]$ with $q\in\Z$.
Hence $\varrho$ is strictly increasing, and $\varrho^{-1}$ is affine on each image interval $\varrho([m,m+1])=[\varrho(m),\varrho(m+1)]$.
Since $\varrho$ is odd and strictly increasing, $\epsilon x>R$ if and only if $\varrho(\epsilon x)=\epsilon\varrho(x)>\varrho(R)$.
\end{proof}

\begin{definition}[Interiors]
\label{def:flfam-interior}
For $n\geq1$ and a partition $F$ of $D^n\times B$, the \emph{interior} of $F$ is the partition $\operatorname{int}F=(\varrho^n\times\id_B)^*F^\circ$ of $\R^n\times B$ (\lk{notation.13.6.7}{Notation\nobreakspace 13.6.7\null }, \lk{notation.13.8.1}{Notation\nobreakspace 13.8.1\null }, \lk{definition.13.2.9}{Definition\nobreakspace 13.2.9\null }); for $n=0$, put $\operatorname{int}F=F$.
\end{definition}

\begin{construction}[Closed-cube extension]
\label{con:flfam-closed-cube-extension}
Let $n,k\geq0$, $0\leq r\leq n$, let $P$ be a parameter polytope, put $B=\DSt{k}\times P$, and let $E\in\Past^{\geq r}(\FlagR{n}\times B)$ (\lk{definition.13.6.2}{Definition\nobreakspace 13.6.2\null }).
For $J\subseteq\{1,\ldots,n\}$ and $\epsilon\in\{-,+\}^J$, write
\[
  \Psi_J^\epsilon\colon\mathring D^n_{J,\epsilon}\times B\xrightarrow{\;\cong\;}\R^{n-\abs{J}}\times B,
  \qquad
  \Psi_J^\epsilon(u,b)=\bigl(\varrho^{-(n-\abs{J})}(p_J u),b\bigr)
\]
for the \emph{face chart} (\lk{notation.13.8.1}{Notation\nobreakspace 13.8.1\null }, \lk{notation.13.6.7}{Notation\nobreakspace 13.6.7\null }, \lk{notation.13.6.1}{Notation\nobreakspace 13.6.1\null }).
The \emph{closed-cube extension} $\widehat E$ is the collection of subsets $(\Psi_J^\epsilon)^{-1}(C)\subseteq D^n\times B$ over all $J\subseteq\{1,\ldots,n\}$, $\epsilon\in\{-,+\}^J$, and strata $C\in E_J^\epsilon$ (\lk{definition.13.6.9}{Definition\nobreakspace 13.6.9\null }).
\end{construction}

\begin{definition}[Uniform facet collars]
\label{def:flfam-facet-collars}
Let $n\geq1$, $k\geq0$, let $P$ be a parameter polytope, put $B=\DSt{k}\times P$, and let $F$ be a partition of $D^n\times B$ into nonempty connected subsets, each contained in a single $\mathring D^n_{J,\epsilon}\times B_j$ (\lk{notation.13.8.1}{Notation\nobreakspace 13.8.1\null }).
For every $(J,\epsilon)\in\mathcal F_n$, the \emph{collar profile} of $F$ at $(J,\epsilon)$ is the partition $F_J^\epsilon=(\zeta_J^\epsilon\times\id_B)^*F$ of $D^{n-\abs{J}}\times B$ (\lk{notation.13.8.1}{Notation\nobreakspace 13.8.1\null }, \lk{definition.13.2.9}{Definition\nobreakspace 13.2.9\null }).
For $\delta\in(0,1)$, say that $F$ admits \emph{uniform facet collars of width $\delta$} (and call $\delta$ a \emph{collar width} of $F$) if for every $1\leq i\leq n$ and every $\epsilon\in\{-,+\}$,
\[
  (\kappa_{\{i\}}^\epsilon\times\id_B)^*F=F_{\{i\}}^\epsilon\times[0,\delta)_{\mathrm{st}}
  \qquad\text{on }D^{n-1}\times[0,\delta)\times B.
\]
Say that $F$ admits \emph{uniform facet collars} if it admits uniform facet collars of some width $\delta\in(0,1)$.
\end{definition}

For $n,k\geq0$ and a parameter polytope $P$, stratify $D^n\times B$ ($B=\DSt{k}\times P$) by the products of the open faces of $D^n$ (\lk{notation.13.8.1}{Notation\nobreakspace 13.8.1\null }) with the rows of $B$.
Then $D^n\times B\in\PLStrat$ (\lk{section*.1321}{Proposition\nobreakspace 11.4.3\null \nobreakspace\textup{{\textup  {(i)}}\null }}): the interval $D^1$ is isomorphic to the face-stratified simplex $\Delta^1$ (\lk{section*.1326}{Lemma\nobreakspace 11.4.8\null \nobreakspace\textup{{\textup  {(ii)}}\null }}), and $B\in\PLStrat$ by \lk{lemma.11.4.7}{Lemma\nobreakspace 11.4.7\null } and \lk{lemma.11.2.37}{Lemma\nobreakspace 11.2.37\null }.
For every substratification $F$ of $D^n\times B$, its restriction $F^\circ$ to the open cube belongs to $\PLStrat$ (\lk{lemma.11.2.36}{Lemma\nobreakspace 11.2.36\null }).

\begin{definition}[Normal families]
\label{def:flfam-local-normal}
Let $k\geq0$, let $P$ be a parameter polytope, and put $B=\DSt{k}\times P$.
For $n=0$, let $\Norm_{0,k}^{\geq0}(P)$ be the one-element set consisting of the row stratification $\{B_0,\ldots,B_k\}$ of $D^0\times B$.
For $n\geq1$ and $0\leq r\leq n$, a \emph{normal family} of dimension threshold $r$ over $B$ is a substratification $F$ of $D^n\times B$ (\lk{definition.13.2.11}{Definition\nobreakspace 13.2.11\null }) satisfying the following two conditions:
\begin{enumerate}[label=\textup{(\arabic*)}]
  \item\ilb{item:flfam-local-normal-open-skeleton-submersion-cube-interior} $F^\circ$ is flagged-stratified on $\mathring D^n\times B$ with dimension threshold $r$ (\lk{definition.13.2.25}{Definition\nobreakspace 13.2.25\null }, \lk{definition.13.2.13}{Definition\nobreakspace 13.2.13\null });
  \item\ilb{item:flfam-local-normal-compatible-collar-profiles-signed-face} $F$ admits uniform facet collars (\lk{definition.13.8.6}{Definition\nobreakspace 13.8.6\null }).
\end{enumerate}
Write $\Norm_{n,k}^{\geq r}(P)$ for the set of normal families of dimension threshold $r$ over $B=\DSt{k}\times P$, and put
\[
  \Norm_{n,k}(P)=\Norm_{n,k}^{\geq0}(P),
  \qquad
  \Norm_{n,k,p}^{\geq r}=\Norm_{n,k}^{\geq r}(\Delta^p),
  \qquad
  \Norm_{n,k,p}=\Norm_{n,k,p}^{\geq0}.
\]
\end{definition}

\begin{lemma}[Facet collars give collars at every face]
\label{lem:flfam-simultaneous-collars}
Let $n\geq1$, $k\geq0$, let $P$ be a parameter polytope, put $B=\DSt{k}\times P$, and let $F$ be a partition of $D^n\times B$ with uniform facet collars of width $\delta\in(0,1)$ (\lk{definition.13.8.6}{Definition\nobreakspace 13.8.6\null }).
Then for every $(J,\epsilon)\in\mathcal F_n$ and every $\delta'\in(0,\delta]$, one has
\[
  (\kappa_J^\epsilon\times\id_B)^*F=F_J^\epsilon\times[0,\delta')_{\mathrm{st}}^J
  \qquad\text{on }D^{n-\abs{J}}\times[0,\delta')^J\times B.
\]
For every disjoint nonempty $J,K\subseteq\{1,\ldots,n\}$ with $\epsilon\in\{-,+\}^J$ and $\eta\in\{-,+\}^K$, in \lk{section*.1505}{Notation\nobreakspace 13.6.1\null \nobreakspace\textup{{\textup  {(3)}}\null }}, one has $(F_J^\epsilon)_{K^{\setminus J}}^{\eta^{\setminus J}}=F_{J\cup K}^{\epsilon\sqcup\eta}$.
Whenever $\abs{J}<n$, the collar profile $F_J^\epsilon$ refines the open faces of $D^{n-\abs{J}}$ and the rows of $B$, and admits uniform facet collars of width $\delta$.
\end{lemma}
\begin{proof}[prf:flfam-simultaneous-collars]
We first prove $(\kappa_J^\epsilon\times\id_B)^*F=F_J^\epsilon\times[0,\delta)_{\mathrm{st}}^J$ by induction on $\abs{J}\geq1$.
The base case $\abs{J}=1$ is the hypothesis.
For $\abs{J}\geq2$, pick $i\in J$ and set $J'=J\setminus\{i\}$ and $\epsilon'=\epsilon|_{J'}$.
Write $\tilde\kappa_{J'}^{\epsilon'}\colon D^{n-\abs{J}}\times[0,\delta)^{J'}\to D^{n-1}$ for the collar insertion into the positions of $J'$ inside $\{1,\ldots,n\}\setminus\{i\}$, and $\tilde\zeta_{\{i\}}^{\epsilon_i}\colon D^{n-\abs{J}}\to D^{n-\abs{J'}}$ for inserting $\epsilon_i$ at the position of $i$ inside $\{1,\ldots,n\}\setminus J'$.
Identifying $[0,\delta)^J=[0,\delta)^{J'}\times[0,\delta)$, checking each coordinate yields the three identities
\begin{equations*}[rCl]
  \kappa_J^\epsilon&=&\kappa_{\{i\}}^{\epsilon_i}\circ\bigl(\tilde\kappa_{J'}^{\epsilon'}\times\id_{[0,\delta)}\bigr),\\
  \zeta_{\{i\}}^{\epsilon_i}\circ\tilde\kappa_{J'}^{\epsilon'}&=&\kappa_{J'}^{\epsilon'}\circ\bigl(\tilde\zeta_{\{i\}}^{\epsilon_i}\times\id_{[0,\delta)^{J'}}\bigr),\\
  \zeta_{J'}^{\epsilon'}\circ\tilde\zeta_{\{i\}}^{\epsilon_i}&=&\zeta_J^\epsilon.
\end{equations*}
Since $[0,\delta)_{\mathrm{st}}$ and $[0,\delta)_{\mathrm{st}}^{J'}$ are partitions into connected subsets, applying the single-facet collar at $(i,\epsilon_i)$, the induction hypothesis at $(J',\epsilon')$, and \lk{lemma.13.3.3}{Lemma\nobreakspace 13.3.3\null }\lk{section*.1381}{\textup{{\textup  {(i)}}\null }},\lk{section*.1382}{\textup{{\textup  {(ii)}}\null }} gives
\begin{equations*}[rCl]
  (\kappa_J^\epsilon\times\id_B)^*F
  &=&\bigl((\tilde\kappa_{J'}^{\epsilon'}\times\id_B)^*F_{\{i\}}^{\epsilon_i}\bigr)\times[0,\delta)_{\mathrm{st}}\\
  &=&\Bigl((\tilde\zeta_{\{i\}}^{\epsilon_i}\times\id_{[0,\delta)^{J'}}\times\id_B)^*\bigl(F_{J'}^{\epsilon'}\times[0,\delta)_{\mathrm{st}}^{J'}\bigr)\Bigr)\times[0,\delta)_{\mathrm{st}}\\
  &=&\bigl((\tilde\zeta_{\{i\}}^{\epsilon_i}\times\id_B)^*F_{J'}^{\epsilon'}\bigr)\times[0,\delta)_{\mathrm{st}}^{J'}\times[0,\delta)_{\mathrm{st}}\\
  &=&F_J^\epsilon\times[0,\delta)_{\mathrm{st}}^J.
\end{equations*}
Pulling this identity back along the inclusion $D^{n-\abs{J}}\times[0,\delta')^J\times B\hookrightarrow D^{n-\abs{J}}\times[0,\delta)^J\times B$ via \lk{lemma.13.3.3}{Lemma\nobreakspace 13.3.3\null }\lk{section*.1381}{\textup{{\textup  {(i)}}\null }},\lk{section*.1382}{\textup{{\textup  {(ii)}}\null }} yields width shrinkage to every $\delta'\in(0,\delta]$.
For disjoint nonempty $J,K\subseteq\{1,\ldots,n\}$ with signs $\epsilon,\eta$, we have $\zeta_J^\epsilon\circ\zeta_{K^{\setminus J}}^{\eta^{\setminus J}}=\zeta_{J\cup K}^{\epsilon\sqcup\eta}$, so \lk{section*.1381}{Lemma\nobreakspace 13.3.3\null \nobreakspace\textup{{\textup  {(i)}}\null }} gives $(F_J^\epsilon)_{K^{\setminus J}}^{\eta^{\setminus J}}=F_{J\cup K}^{\epsilon\sqcup\eta}$.

Now let $\abs{J}<n$ and put $m=n-\abs{J}\geq1$.
The pieces of $F_J^\epsilon$ are the connected components of the nonempty sets $(\zeta_J^\epsilon\times\id_B)^{-1}(S)$ ($S\in F$), so they are nonempty and connected (\lk{definition.13.2.9}{Definition\nobreakspace 13.2.9\null }).
If $S\subseteq\mathring D^n_{L,\lambda}\times B_j$, then $(\zeta_J^\epsilon)^{-1}(\mathring D^n_{L,\lambda})$ is empty or a single open face of $D^m$, so every piece lies in an open face of $D^m$ times $B_j$.
Fix $1\leq i\leq m$ and $\eta\in\{-,+\}$, let $i'\in\{1,\ldots,n\}\setminus J$ be the position corresponding to $i$, and put $K=\{i'\}$.
Write $\tilde\kappa_{\{i\}}^\eta\colon D^{m-1}\times[0,\delta)\to D^m$ for the single-facet collar insertion of $D^m$, and $\iota\colon D^{m-1}\times[0,\delta)\to D^{m-1}\times[0,\delta)^{J\cup K}$ for $\iota(y,w)=(y,(0_J,w))$, with $w$ in coordinate $i'$.
Checking each coordinate gives $\zeta_J^\epsilon\circ\tilde\kappa_{\{i\}}^\eta=\kappa_{J\cup K}^{\epsilon\sqcup\eta}\circ\iota$.
The component pullback of $[0,\delta)_{\mathrm{st}}^{J\cup K}$ along $w\mapsto(0_J,w)$ is $[0,\delta)_{\mathrm{st}}$, because the only strata meeting the image are $\{0\}^J\times\{0\}$ and $\{0\}^J\times(0,\delta)$ (\lk{definition.13.2.9}{Definition\nobreakspace 13.2.9\null }).
Hence the simultaneous collar at $(J\cup K,\epsilon\sqcup\eta)$, \lk{lemma.13.3.3}{Lemma\nobreakspace 13.3.3\null }\lk{section*.1381}{\textup{{\textup  {(i)}}\null }},\lk{section*.1382}{\textup{{\textup  {(ii)}}\null }}, and $(F_J^\epsilon)_{\{i\}}^\eta=F_{J\cup K}^{\epsilon\sqcup\eta}$ give
\[
  (\tilde\kappa_{\{i\}}^\eta\times\id_B)^*F_J^\epsilon
  =(\iota\times\id_B)^*\bigl(F_{J\cup K}^{\epsilon\sqcup\eta}\times[0,\delta)_{\mathrm{st}}^{J\cup K}\bigr)
  =(F_J^\epsilon)_{\{i\}}^\eta\times[0,\delta)_{\mathrm{st}},
\]
so $F_J^\epsilon$ admits uniform facet collars of width $\delta$.
\end{proof}

\begin{lemma}[A facet-collared partition is determined by its restriction to the open cube]
\label{lem:flfam-collared-interior}
Let $n\geq1$, $k\geq0$, let $P$ be a parameter polytope, put $B=\DSt{k}\times P$, and let $F,F'$ be partitions of $D^n\times B$ admitting uniform facet collars (\lk{definition.13.8.6}{Definition\nobreakspace 13.8.6\null }).
If $F^\circ=(F')^\circ$, then $F=F'$.
\end{lemma}
\begin{proof}[prf:flfam-collared-interior]
Let $\delta,\delta'\in(0,1)$ be collar widths of $F$ and $F'$ and put $\delta_0=\min\{\delta,\delta'\}$, so \lk{lemma.13.8.8}{Lemma\nobreakspace 13.8.8\null } supplies simultaneous collars of width $\delta_0$ for both $F$ and $F'$.
Fix $(J,\epsilon)\in\mathcal F_n$, put $m=n-\abs{J}$, and define
\[
  j_+\colon\mathring D^m\times B\longrightarrow D^m\times[0,\delta_0)^J\times B,
  \qquad
  j_+(y,b)=\bigl(y,(\delta_0/2,\ldots,\delta_0/2),b\bigr)
\]
(with $\mathring D^0=\{0\}$ when $m=0$).
For every $(y,b)\in\mathring D^m\times B$, $(\kappa_J^\epsilon\times\id_B)(j_+(y,b))$ lies in $\mathring D^n\times B$.
Because $(\delta_0/2,\ldots,\delta_0/2)$ lies in the single connected stratum $(0,\delta_0)^J$ of $[0,\delta_0)_{\mathrm{st}}^J$, pulling the simultaneous collar identities of $F$ and $F'$ back along $j_+$ via \lk{lemma.13.3.3}{Lemma\nobreakspace 13.3.3\null }\lk{section*.1381}{\textup{{\textup  {(i)}}\null }},\lk{section*.1382}{\textup{{\textup  {(ii)}}\null }} gives
\[
  (F_J^\epsilon)^\circ
  =j_+^*\bigl(F_J^\epsilon\times[0,\delta_0)_{\mathrm{st}}^J\bigr)
  =\bigl((\kappa_J^\epsilon\times\id_B)\circ j_+\bigr)^*F^\circ
  =\bigl((\kappa_J^\epsilon\times\id_B)\circ j_+\bigr)^*(F')^\circ
  =((F')_J^\epsilon)^\circ.
\]
Since $\zeta_J^\epsilon\times\id_B$ maps $\mathring D^m\times B$ homeomorphically onto $\mathring D^n_{J,\epsilon}\times B$, we obtain $F|_{\mathring D^n_{J,\epsilon}\times B}=F'|_{\mathring D^n_{J,\epsilon}\times B}$ for every $(J,\epsilon)\in\mathcal F_n$.
Because $F$ and $F'$ refine the partition into open faces $\mathring D^n_{J,\epsilon}\times B$ and agree on $\mathring D^n\times B$ as well, we obtain $F=F'$.
\end{proof}

\begin{lemma}[Facet collars are stable under base change and products with $D^1$]
\label{lem:flfam-collar-stability}
Let $n\geq1$, $k\geq0$, let $P$ be a parameter polytope, put $B=\DSt{k}\times P$, and let $F$ be a partition of $D^n\times B$ with uniform facet collars of width $\delta\in(0,1)$ (\lk{definition.13.8.6}{Definition\nobreakspace 13.8.6\null }).
\begin{enumerate}[label=\textup{(\roman*)}]
  \item\ilb{item:flfam-collared-collars-row-preserving-base-change} For every row-preserving PL map $g\colon B'\to B$ ($B'=\DSt{\ell}\times P'$, \lk{definition.13.3.1}{Definition\nobreakspace 13.3.1\null }), the base change $g^*F$ (\lk{definition.13.3.2}{Definition\nobreakspace 13.3.2\null }) refines the open faces and rows and admits uniform facet collars of width $\delta$, with $(g^*F)_J^\epsilon=g^*(F_J^\epsilon)$ for every $(J,\epsilon)\in\mathcal F_n$.
  \item\ilb{item:flfam-collared-collars-insertion-spatial-interval} The product $F\times D^1$ on $D^{n+1}\times B$ (in the last spatial coordinate) refines the open faces and rows and admits uniform facet collars of width $\delta$.
  Moreover, $B\times D^1$ on $D^1\times B$ admits uniform facet collars of every width $\delta'\in(0,1)$.
\end{enumerate}
\end{lemma}
\begin{proof}[prf:flfam-collar-stability]
\emph{Assertion~\lk{section*.1537}{\textup{{\textup  {(i)}}\null }}.}
By \lk{definition.13.3.2}{Definition\nobreakspace 13.3.2\null }, every piece of $g^*F$ over a row $B'_m$ is a connected component of $(\id_{D^n}\times g_m)^{-1}(S)$ for some $S\in F$ contained in some $\mathring D^n_{L,\lambda}\times B_{j(m)}$, hence lies in $\mathring D^n_{L,\lambda}\times B'_m$.
For every $(J,\epsilon)\in\mathcal F_n$, \lk{section*.1384}{Lemma\nobreakspace 13.3.3\null \nobreakspace\textup{{\textup  {(iv)}}\null }} gives $(g^*F)_J^\epsilon=(\zeta_J^\epsilon\times\id_{B'})^*(g^*F)=g^*(F_J^\epsilon)$, and applying \lk{lemma.13.8.8}{Lemma\nobreakspace 13.8.8\null }, \lk{section*.1384}{Lemma\nobreakspace 13.3.3\null \nobreakspace\textup{{\textup  {(iv)}}\null }}, and \lk{section*.1382}{Lemma\nobreakspace 13.3.3\null \nobreakspace\textup{{\textup  {(ii)}}\null }} over each row $B'_m$ gives
\[
  (\kappa_J^\epsilon\times\id_{B'})^*(g^*F)
  =g^*\bigl((\kappa_J^\epsilon\times\id_B)^*F\bigr)
  =g^*\bigl(F_J^\epsilon\times[0,\delta)_{\mathrm{st}}^J\bigr)
  =g^*(F_J^\epsilon)\times[0,\delta)_{\mathrm{st}}^J.
\]
In particular, $g^*F$ admits uniform facet collars of width $\delta$.

\emph{Assertion~\lk{section*.1538}{\textup{{\textup  {(ii)}}\null }}.}
On $D^{n+1}\times B$: for $1\leq i\leq n$, $\kappa_{\{i\}}^\epsilon$ acts as $\kappa_{\{i\}}^\epsilon\times\id_{D^1}$, so \lk{section*.1382}{Lemma\nobreakspace 13.3.3\null \nobreakspace\textup{{\textup  {(ii)}}\null }} gives $(\kappa_{\{i\}}^\epsilon\times\id_B)^*(F\times D^1)=(F_{\{i\}}^\epsilon\times D^1)\times[0,\delta)_{\mathrm{st}}$; for $i=n+1$, $\kappa_{\{n+1\}}^\epsilon(y,w)=(y,\epsilon(1-w))$ pulls $D^1$ back to $[0,\delta)_{\mathrm{st}}$, giving $(\kappa_{\{n+1\}}^\epsilon\times\id_B)^*(F\times D^1)=F\times[0,\delta)_{\mathrm{st}}$.
The same single-coordinate computation gives uniform facet collars of every width $\delta'\in(0,1)$ for $B\times D^1$ on $D^1\times B$.
\end{proof}

\begin{theorem}[The normal model]
\label{thm:flfam-normal-model}
Let $n,k\geq0$, $0\leq r\leq n$, let $P$ be a parameter polytope, and put $B=\DSt{k}\times P$.
The interior map (\lk{definition.13.8.4}{Definition\nobreakspace 13.8.4\null }) and closed-cube extension (\lk{construction.13.8.5}{Construction\nobreakspace 13.8.5\null }) define mutually inverse bijections
\[
  \operatorname{int}\colon\Norm_{n,k}^{\geq r}(P)\xrightarrow{\;\cong\;}\Past^{\geq r}(\FlagR{n}\times B),
  \qquad
  \operatorname{int}^{-1}(E)=\widehat E
\]
(\lk{definition.13.8.7}{Definition\nobreakspace 13.8.7\null }, \lk{definition.13.6.2}{Definition\nobreakspace 13.6.2\null }).
\end{theorem}
\begin{proof}[prf:flfam-normal-model]
\emph{Step~1: $\operatorname{int}$ maps $\Norm_{n,k}^{\geq r}(P)$ into $\Past^{\geq r}(\FlagR{n}\times B)$.}
For $n=0$, both sets consist solely of the row partition of $B$, and $\operatorname{int}$ is the identity.
Assume $n\geq1$ and let $F\in\Norm_{n,k}^{\geq r}(P)$ have collar width $\delta\in(0,1)$.
Set $E=\operatorname{int}F=(\varrho^n\times\id_B)^*F^\circ$ and $R=\varrho^{-1}(1-\delta)>0$.
By \lk{section*.1533}{Definition\nobreakspace 13.8.7\null \nobreakspace\textup{{\textup  {(1)}}\null }}, \lk{proposition.13.5.3}{Proposition\nobreakspace 13.5.3\null } and \lk{section*.1477}{Lemma\nobreakspace 13.5.4\null \nobreakspace\textup{{\textup  {(ii)}}\null }} applied to $\varrho^n\times\id_B$, and \lk{corollary.13.4.44}{Corollary\nobreakspace 13.4.44\null }, $E$ is a flagged-stratified family over $B$ of dimension threshold $r$.
For every $1\leq i\leq n$ and $\epsilon\in\{-,+\}$, \lk{lemma.13.8.3}{Lemma\nobreakspace 13.8.3\null } shows that $\varrho^n\times\id_B$ maps $\{\epsilon x_i>R\}\times B$ into $\kappa_{\{i\}}^\epsilon(\mathring D^{n-1}\times(0,\delta))\times B$, where \lk{section*.1534}{Definition\nobreakspace 13.8.7\null \nobreakspace\textup{{\textup  {(2)}}\null }} makes $F$ independent of the collar coordinate.
Hence $E\in\Past^{\geq r}(\FlagR{n}\times B)$ with end radius $R$.

\emph{Step~2: closed-cube extension maps $\Past^{\geq r}(\FlagR{n}\times B)$ into $\Norm_{n,k}^{\geq r}(P)$ with $\operatorname{int}\widehat E=E$.}
We prove by induction on $n\geq0$ that for every $0\leq r\leq n$ and every $E\in\Past^{\geq r}(\FlagR{n}\times B)$ (with end radius $R>0$ when $n\geq1$), its closed-cube extension $\widehat E$ (\lk{construction.13.8.5}{Construction\nobreakspace 13.8.5\null }) belongs to $\Norm_{n,k}^{\geq r}(P)$, satisfies $\operatorname{int}\widehat E=E$, and when $n\geq1$ has collar width $\delta=1-\varrho(R)\in(0,1)$.
For $n=0$, $\widehat E=E$ is the row partition of $B$.
Assume $n\geq1$ and put $T=R+1$ and $\delta=1-\varrho(R)\in(0,1)$.
By \lk{section*.1515}{Lemma\nobreakspace 13.6.10\null \nobreakspace\textup{{\textup  {(ii)}}\null }}, $\widehat E$ partitions $D^n\times B$ into nonempty connected subsets refining the open faces $\mathring D^n_{J,\epsilon}\times B_j$.
Define the PL clamp $\chi\colon[-1,1]\to[-T,T]$ by $\chi(u)=\operatorname{sgn}(u)\min\{\abs{\varrho^{-1}(u)},T\}$ for $\abs{u}<1$ and $\chi(\pm1)=\pm T$ (\lk{lemma.13.8.3}{Lemma\nobreakspace 13.8.3\null }).
For every open face $\mathring D^n_{J,\epsilon}$ and every $(u,b)\in\mathring D^n_{J,\epsilon}\times B$, writing $y=\varrho^{-(n-\abs{J})}(p_J u)$, the vectors $\chi^n(u)$ and $\iota_{J,T}^\epsilon(y)$ agree off $\{i\notin J:\abs{\varrho^{-1}(u_i)}>T\}$, where both $i$th coordinates have the same sign and absolute value strictly greater than $R$; hence \lk{lemma.13.6.8}{Lemma\nobreakspace 13.6.8\null } gives $\widehat E|_{\mathring D^n_{J,\epsilon}\times B}=((\chi^n|_{\mathring D^n_{J,\epsilon}})\times\id_B)^*E$.
Since $[-T,T]^n\times B$ is a compact closed subpolyhedron of $\R^n\times B$ (\lk{lemma.11.1.24}{Lemma\nobreakspace 11.1.24\null }), taking a common refinement of a compatible locally finite triangulation of $E\in\PLStrat$ (\lk{corollary.13.4.44}{Corollary\nobreakspace 13.4.44\null }) with a triangulation containing $[-T,T]^n\times B$ as a subcomplex (\lk{section*.1240}{Lemma\nobreakspace 11.1.13\null \nobreakspace\textup{{\textup  {(i)}}\null }}) restricts to a finite triangulation of $[-T,T]^n\times B$ compatible with $E$ (\lk{lemma.11.1.12}{Lemma\nobreakspace 11.1.12\null }).
Applying \lk{proposition.A.11.10}{Proposition\nobreakspace A.11.10\null } to the PL map $\chi^n\times\id_B\colon D^n\times B\to[-T,T]^n\times B$, starting from this finite triangulation of $[-T,T]^n\times B$ and a finite face-compatible triangulation of $D^n\times B$, produces a finite triangulation of $D^n\times B$ compatible with $\widehat E$.

Fix $1\leq i\leq n$ and $\epsilon\in\{-,+\}$.
By \lk{section*.1515}{Lemma\nobreakspace 13.6.10\null \nobreakspace\textup{{\textup  {(ii)}}\null }}, $E_{\{i\}}^\epsilon\in\Past^{\geq r_{\{i\}}}(\FlagR{n-1}\times B)$ with end radius $R$ (or the row partition of $B$ when $n=1$).
By the induction hypothesis on $n-1$, $A_i^\epsilon=\widehat{E_{\{i\}}^\epsilon}\in\Norm_{n-1,k}^{\geq r_{\{i\}}}(P)$; in particular $A_i^\epsilon\in\PLStrat$.
For every open face $\mathring D^n_{J,\mu}$ of $D^n$, $(\kappa_{\{i\}}^\epsilon)^{-1}(\mathring D^n_{J,\mu})$ is empty if $i\in J$ and $\mu_i\neq\epsilon$, and otherwise equals $\mathring D^{n-1}_{K,\eta}\times I$, where $(K,\eta)=((J\setminus\{i\})^{\setminus\{i\}},(\mu|_{J\setminus\{i\}})^{\setminus\{i\}})$ (\lk{section*.1505}{Notation\nobreakspace 13.6.1\null \nobreakspace\textup{{\textup  {(3)}}\null }}) and $I=\{0\}$ if $i\in J$ or $I=(0,\delta)$ if $i\notin J$.
For every $(y,w)\in D^{n-1}\times[0,\delta)$, we have $1-w>1-\delta=\varrho(R)$, so \lk{lemma.13.8.3}{Lemma\nobreakspace 13.8.3\null } gives $\epsilon\chi(\epsilon(1-w))>R$, and $p_{\{i\}}(\chi^n(\kappa_{\{i\}}^\epsilon(y,w)))=\chi^{n-1}(y)$ (empty when $n=1$).
By \lk{lemma.13.6.8}{Lemma\nobreakspace 13.6.8\null }, $(\chi^n(\kappa_{\{i\}}^\epsilon(y,w)),b)$ and $(\iota_{\{i\},T}^\epsilon(\chi^{n-1}(y)),b)$ lie in the same stratum of $E$ independently of $w\in[0,\delta)$.
By \lk{lemma.13.3.3}{Lemma\nobreakspace 13.3.3\null }\lk{section*.1381}{\textup{{\textup  {(i)}}\null }},\lk{section*.1382}{\textup{{\textup  {(ii)}}\null }}, $E_{\{i\}}^\epsilon=(\iota_{\{i\},T}^\epsilon\times\id_B)^*E$, and the $\chi^{n-1}$-description of $A_i^\epsilon$ (trivial when $n=1$), on every $\mathring D^{n-1}_{K,\eta}\times I\times B$ we obtain
\[
  \bigl((\kappa_{\{i\}}^\epsilon\times\id_B)^*\widehat E\bigr)\big|_{\mathring D^{n-1}_{K,\eta}\times I\times B}
  =\bigl(A_i^\epsilon\big|_{\mathring D^{n-1}_{K,\eta}\times B}\bigr)\times I.
\]
Since both $(\kappa_{\{i\}}^\epsilon\times\id_B)^*\widehat E$ and $A_i^\epsilon\times[0,\delta)_{\mathrm{st}}$ refine the sets $\mathring D^{n-1}_{K,\eta}\times I\times B$, they coincide: $(\kappa_{\{i\}}^\epsilon\times\id_B)^*\widehat E=A_i^\epsilon\times[0,\delta)_{\mathrm{st}}$.
Pulling back along $(y,b)\mapsto(y,0,b)$ via \lk{lemma.13.3.3}{Lemma\nobreakspace 13.3.3\null }\lk{section*.1381}{\textup{{\textup  {(i)}}\null }},\lk{section*.1382}{\textup{{\textup  {(ii)}}\null }} identifies $\widehat E_{\{i\}}^\epsilon=A_i^\epsilon=\widehat{E_{\{i\}}^\epsilon}$.

The $2n+1$ open sets $\mathring D^n\times B$ and $W_{\{i\}}^\epsilon(\delta)\times B$ ($1\leq i\leq n$, $\epsilon\in\{-,+\}$) cover $D^n\times B$, because every $u\in D^n\setminus\mathring D^n$ satisfies $u_i=\epsilon\in\{-1,1\}$ for at least one $i$, hence $\epsilon u_i=1>1-\delta$.
On $\mathring D^n\times B$, $\widehat E^\circ=(\varrho^n\times\id_B)_*E\in\PLStrat$ (\lk{section*.1383}{Lemma\nobreakspace 13.3.3\null \nobreakspace\textup{{\textup  {(iii)}}\null }}) is flagged-stratified with threshold $r$ (\lk{proposition.13.5.3}{Proposition\nobreakspace 13.5.3\null }, \lk{section*.1477}{Lemma\nobreakspace 13.5.4\null \nobreakspace\textup{{\textup  {(ii)}}\null }}).
On each $W_{\{i\}}^\epsilon(\delta)\times B$, the affine PL isomorphism $\kappa_{\{i\}}^\epsilon\times\id_B$ (\lk{section*.1530}{Lemma\nobreakspace 13.8.2\null \nobreakspace\textup{{\textup  {(ii)}}\null }}) transports $A_i^\epsilon\times[0,\delta)_{\mathrm{st}}\in\PLStrat$ (\lk{section*.1529}{Lemma\nobreakspace 13.8.2\null \nobreakspace\textup{{\textup  {(i)}}\null }}, \lk{proposition.11.4.3}{Proposition\nobreakspace 11.4.3\null }) onto $\widehat E|_{W_{\{i\}}^\epsilon(\delta)\times B}$.
By \lk{lemma.11.3.11}{Lemma\nobreakspace 11.3.11\null }, $\widehat E\in\PLStrat$, so $\widehat E\in\Norm_{n,k}^{\geq r}(P)$ with collar width $\delta$ and $\operatorname{int}\widehat E=E$.

\emph{Step~3: $\operatorname{int}$ and $E\mapsto\widehat E$ are mutually inverse.}
Step~2 gives $\operatorname{int}(\widehat E)=E$ for every $E\in\Past^{\geq r}(\FlagR{n}\times B)$.
Given $F\in\Norm_{n,k}^{\geq r}(P)$, Step~1 gives $E=\operatorname{int}F\in\Past^{\geq r}(\FlagR{n}\times B)$ and Step~2 gives $\widehat E\in\Norm_{n,k}^{\geq r}(P)$ with $(\widehat E)^\circ=F^\circ$; for $n=0$ both equal the row partition of $B$, and for $n\geq1$, \lk{lemma.13.8.9}{Lemma\nobreakspace 13.8.9\null } gives $F=\widehat E$.
\end{proof}

\begin{construction}[Continuation across the facets of a normal cube]
\label{con:flfam-normal-continuation}
Let $n\geq1$ and let $F\in\Norm_{n,k}^{\geq r}(P)$ on $D^n$ have collar width $\delta\in(0,1)$ (\lk{definition.13.8.7}{Definition\nobreakspace 13.8.7\null }).
Let $\beta_\delta\colon\R\xrightarrow{\cong}(-1,1)$ be the odd PL homeomorphism equal to $\id$ on $[-(1-\delta),1-\delta]$ and affine on $[1-\delta+m,1-\delta+m+1]$ with $\beta_\delta(1-\delta+m)=1-\delta\cdot2^{-m}$ for every integer $m\geq0$.
The \emph{outward continuation} of $F$ is the partition of $\R^n\times\DSt{k}\times P$ given by
\[
  \operatorname{ext}(F)=\bigl(\beta_\delta^n\times\id_{\DSt{k}\times P}\bigr)^*F^\circ.
\]
\end{construction}

\begin{proposition}[The normal model matches collar profiles with end restrictions]
\label{prop:flfam-normal-model-faces}
Let $n\geq1$, $0\leq r\leq n$, $k\geq0$, let $P$ be a parameter polytope, put $B=\DSt{k}\times P$, and let $F\in\Norm_{n,k}^{\geq r}(P)$ (\lk{definition.13.8.7}{Definition\nobreakspace 13.8.7\null }).
\begin{enumerate}[label=\textup{(\roman*)}]
  \item\ilb{item:flfam-normal-model-collar-widths-correspond-end-radii} A number $\delta\in(0,1)$ is a collar width of $F$ (\lk{definition.13.8.6}{Definition\nobreakspace 13.8.6\null }) if and only if $R=\varrho^{-1}(1-\delta)>0$ is an end radius of $\operatorname{int}F$ (\lk{definition.13.6.2}{Definition\nobreakspace 13.6.2\null }).
  \item\ilb{item:flfam-normal-model-collar-profiles-end-restrictions} For every $(J,\epsilon)\in\mathcal F_n$, one has
  \[
    F_J^\epsilon\in\Norm_{n-\abs{J},k}^{\geq r_J}(P),
    \qquad
    \operatorname{int}(F_J^\epsilon)=(\operatorname{int}F)_J^\epsilon,
    \qquad
    F_J^\epsilon=\widehat{(\operatorname{int}F)_J^\epsilon}
  \]
  (\lk{notation.13.6.5}{Notation\nobreakspace 13.6.5\null }), and for every disjoint nonempty $K\subseteq\{1,\ldots,n\}\setminus J$ and $\eta\in\{-,+\}^K$, $(F_J^\epsilon)_{K^{\setminus J}}^{\eta^{\setminus J}}=F_{J\cup K}^{\epsilon\sqcup\eta}$ (\lk{section*.1505}{Notation\nobreakspace 13.6.1\null \nobreakspace\textup{{\textup  {(3)}}\null }}).
\end{enumerate}
\end{proposition}
\begin{proof}[prf:flfam-normal-model-faces]
Set $E=\operatorname{int}F\in\Past^{\geq r}(\FlagR{n}\times B)$, so $F=\widehat E$ by \lk{theorem.13.8.11}{Theorem\nobreakspace 13.8.11\null }.

If $\delta\in(0,1)$ is a collar width of $F$ and $R=\varrho^{-1}(1-\delta)>0$, then for every $1\leq i\leq n$ and $\epsilon\in\{-,+\}$, \lk{lemma.13.8.3}{Lemma\nobreakspace 13.8.3\null } shows that $\varrho^n\times\id_B$ sends $\{\epsilon x_i>R\}\times B$ into $\kappa_{\{i\}}^\epsilon(\mathring D^{n-1}\times(0,\delta))\times B$, where \lk{definition.13.8.6}{Definition\nobreakspace 13.8.6\null } makes $F$ independent of the collar coordinate; hence $R$ is an end radius of $E$.
Moreover, for every $(J,\epsilon)\in\mathcal F_n$, putting $c=R+1$, $w_c=1-\varrho(c)\in(0,\delta)$, $m=n-\abs{J}$, and $j_c(y,b)=(\varrho^m(y),(w_c,\ldots,w_c),b)$ (with $\varrho^0(0)=0$ when $m=0$), we have $(\varrho^n\times\id_B)\circ(\iota_{J,c}^\epsilon\times\id_B)=(\kappa_J^\epsilon\times\id_B)\circ j_c$.
Applying \lk{lemma.13.8.8}{Lemma\nobreakspace 13.8.8\null }, \lk{definition.13.6.9}{Definition\nobreakspace 13.6.9\null }, and \lk{lemma.13.3.3}{Lemma\nobreakspace 13.3.3\null }\lk{section*.1381}{\textup{{\textup  {(i)}}\null }},\lk{section*.1382}{\textup{{\textup  {(ii)}}\null }} gives
\[
  E_J^\epsilon
  =j_c^*\bigl((\kappa_J^\epsilon\times\id_B)^*F\bigr)
  =j_c^*\bigl(F_J^\epsilon\times[0,\delta)_{\mathrm{st}}^J\bigr)
  =\operatorname{int}(F_J^\epsilon).
\]
By \lk{section*.1515}{Lemma\nobreakspace 13.6.10\null \nobreakspace\textup{{\textup  {(ii)}}\null }} and \lk{theorem.13.8.11}{Theorem\nobreakspace 13.8.11\null } in dimension $m$, $H=\widehat{E_J^\epsilon}\in\Norm_{m,k}^{\geq r_J}(P)$ satisfies $\operatorname{int}H=E_J^\epsilon=\operatorname{int}(F_J^\epsilon)$, hence $H^\circ=(F_J^\epsilon)^\circ$.
When $m=0$, both $F_J^\epsilon$ and $H$ equal the row partition of $B$; when $m\geq1$, \lk{lemma.13.8.8}{Lemma\nobreakspace 13.8.8\null } shows that $F_J^\epsilon$ admits uniform facet collars, so \lk{lemma.13.8.9}{Lemma\nobreakspace 13.8.9\null } yields $F_J^\epsilon=H=\widehat{E_J^\epsilon}\in\Norm_{m,k}^{\geq r_J}(P)$.
The iterated profile formula is \lk{lemma.13.8.8}{Lemma\nobreakspace 13.8.8\null }, proving~\lk{section*.1542}{\textup{{\textup  {(ii)}}\null }}.

Conversely, suppose $R>0$ is an end radius of $E$, and set $\delta=1-\varrho(R)\in(0,1)$.
Fix $1\leq i\leq n$ and $\epsilon\in\{-,+\}$; by~\lk{section*.1542}{\textup{{\textup  {(ii)}}\null }}, $F_{\{i\}}^\epsilon=\widehat{E_{\{i\}}^\epsilon}$.
Write $D^{n-1}\times[0,\delta)$ as the disjoint union of $\mathring D^{n-1}_{K,\eta}\times I$ over $K\subseteq\{1,\ldots,n-1\}$, $\eta\in\{-,+\}^K$, and $I\in\{\{0\},(0,\delta)\}$, let $(K_+,\eta_+)$ be the preimage of $(K,\eta)$ under $\{1,\ldots,n\}\setminus\{i\}\xrightarrow{\cong}\{1,\ldots,n-1\}$, and let $i'$ be the position of $i$ in $\{1,\ldots,n\}\setminus K_+$.
On $\mathring D^{n-1}_{K,\eta}\times\{0\}\times B$, $\kappa_{\{i\}}^\epsilon$ maps into $\mathring D^n_{K_+\cup\{i\},\eta_+\sqcup\epsilon}\times B$ via $\zeta_{\{i\}}^\epsilon$, where \lk{construction.13.8.5}{Construction\nobreakspace 13.8.5\null } and, for $K\neq\varnothing$, \lk{section*.1516}{Lemma\nobreakspace 13.6.10\null \nobreakspace\textup{{\textup  {(iii)}}\null }} give
\[
  \bigl((\kappa_{\{i\}}^\epsilon\times\id_B)^*\widehat E\bigr)\big|_{\mathring D^{n-1}_{K,\eta}\times\{0\}\times B}
  =(\Psi_K^\eta)^*(E_{K_+\cup\{i\}}^{\eta_+\sqcup\epsilon})\times\{0\}
  =(\Psi_K^\eta)^*\bigl((E_{\{i\}}^\epsilon)_K^\eta\bigr)\times\{0\}
  =\bigl(\widehat{E_{\{i\}}^\epsilon}\big|_{\mathring D^{n-1}_{K,\eta}\times B}\bigr)\times\{0\}.
\]
On $\mathring D^{n-1}_{K,\eta}\times(0,\delta)\times B$, $\kappa_{\{i\}}^\epsilon$ maps into $\mathring D^n_{K_+,\eta_+}\times B$ with $i$th coordinate $\epsilon(1-w)$ satisfying $\epsilon\varrho^{-1}(\epsilon(1-w))>R$ (\lk{lemma.13.8.3}{Lemma\nobreakspace 13.8.3\null }).
The family $E_{K_+}^{\eta_+}$ has end radius $R$, by hypothesis if $K=\varnothing$ and by \lk{section*.1515}{Lemma\nobreakspace 13.6.10\null \nobreakspace\textup{{\textup  {(ii)}}\null }} otherwise.
Hence \lk{lemma.13.6.8}{Lemma\nobreakspace 13.6.8\null } and, for $K\neq\varnothing$, \lk{section*.1516}{Lemma\nobreakspace 13.6.10\null \nobreakspace\textup{{\textup  {(iii)}}\null }} identify the pullback of $E_{K_+}^{\eta_+}$ along $(y,w,b)\mapsto(\iota_{\{i'\},\varrho^{-1}(1-w)}^\epsilon(y),b)$ with $(E_{K_+}^{\eta_+})_{\{i'\}}^\epsilon\times(0,\delta)=(E_{\{i\}}^\epsilon)_K^\eta\times(0,\delta)$, whence
\[
  \bigl((\kappa_{\{i\}}^\epsilon\times\id_B)^*\widehat E\bigr)\big|_{\mathring D^{n-1}_{K,\eta}\times(0,\delta)\times B}
  =\bigl(\widehat{E_{\{i\}}^\epsilon}\big|_{\mathring D^{n-1}_{K,\eta}\times B}\bigr)\times(0,\delta).
\]
Because both $(\kappa_{\{i\}}^\epsilon\times\id_B)^*\widehat E$ and $F_{\{i\}}^\epsilon\times[0,\delta)_{\mathrm{st}}$ refine the sets $\mathring D^{n-1}_{K,\eta}\times I\times B$, they coincide on $D^{n-1}\times[0,\delta)\times B$, so $\delta$ is a collar width of $F$.
This proves~\lk{section*.1541}{\textup{{\textup  {(i)}}\null }}.
\end{proof}

\begin{definition}[Normal boundary profiles]
\label{def:flfam-boundary-diagrams}
Let $n,k\geq0$, $0\leq r\leq n$, and let $P$ be a parameter polytope.
Define the set of \emph{normal boundary profiles}
\[
  \ProfOp_{n,k}^{\geq r}(P)=\lim_{(J,\epsilon)\in\mathcal F_n}\Norm_{n-\abs{J},k}^{\geq r_J}(P),
\]
where for $(J,\epsilon)\leq(J\cup K,\epsilon\sqcup\eta)$ in $\mathcal F_n$ the transition map is the identity if $K=\varnothing$ and the collar-profile restriction $F'\mapsto(F')_{K^{\setminus J}}^{\eta^{\setminus J}}$ if $K\neq\varnothing$ (\lk{proposition.13.8.13}{Proposition\nobreakspace 13.8.13\null }, \lk{section*.1509}{Lemma\nobreakspace 13.6.6\null \nobreakspace\textup{{\textup  {(ii)}}\null }}), with $\ProfOp_{0,k}^{\geq0}(P)=\{\bullet\}$ since $\mathcal F_0=\varnothing$.
Write $\partial\colon\Norm_{n,k}^{\geq r}(P)\to\ProfOp_{n,k}^{\geq r}(P)$ for the boundary map $F\mapsto(F_J^\epsilon)_{(J,\epsilon)\in\mathcal F_n}$, and put
\[
  \ProfOp_{n,k}(P)=\ProfOp_{n,k}^{\geq0}(P),
  \qquad
  \ProfOp_{n,k,p}^{\geq r}=\ProfOp_{n,k}^{\geq r}(\Delta^p),
  \qquad
  \ProfOp_{n,k,p}=\ProfOp_{n,k,p}^{\geq0}.
\]
When $n\geq1$, a real number $\delta\in(0,1)$ is a \emph{common collar width} of $B=(B_J^\epsilon)_{(J,\epsilon)\in\mathcal F_n}\in\ProfOp_{n,k}^{\geq r}(P)$ if $\delta$ is a collar width of $B_J^\epsilon$ (\lk{definition.13.8.6}{Definition\nobreakspace 13.8.6\null }) for every $(J,\epsilon)\in\mathcal F_n$ with $\abs{J}<n$ (vacuously satisfied by every $\delta\in(0,1)$ when $n=1$).
\end{definition}

\begin{lemma}[Every normal boundary profile admits a common collar width]
\label{lem:flfam-common-collar-width}
For every $n\geq1$, $0\leq r\leq n$, $k\geq0$, and parameter polytope $P$, every $B\in\ProfOp_{n,k}^{\geq r}(P)$ (\lk{definition.13.8.14}{Definition\nobreakspace 13.8.14\null }) admits a common collar width $\delta\in(0,1)$.
\end{lemma}
\begin{proof}[prf:flfam-common-collar-width]
When $n=1$, every $\delta\in(0,1)$ is a common collar width.
When $n\geq2$, each $B_J^\epsilon$ with $\abs{J}<n$ has a collar width $\delta_J^\epsilon\in(0,1)$ (\lk{definition.13.8.7}{Definition\nobreakspace 13.8.7\null }); their minimum $\delta=\min_{\abs{J}<n}\delta_J^\epsilon\in(0,1)$ is a collar width of every $B_J^\epsilon$ ($\abs{J}<n$) by width shrinkage (\lk{lemma.13.8.8}{Lemma\nobreakspace 13.8.8\null }).
\end{proof}

\begin{corollary}[Boundary profiles of normal families]
\label{cor:flfam-normal-boundary-bijection}
Let $n,k\geq0$, $0\leq r\leq n$, let $P$ be a parameter polytope, and put $B=\DSt{k}\times P$.
The interior map induces a bijection $\operatorname{int}\colon\ProfOp_{n,k}^{\geq r}(P)\xrightarrow{\cong}\partial\Past^{\geq r}(\FlagR{n}\times B)$ (\lk{definition.13.8.14}{Definition\nobreakspace 13.8.14\null }, \lk{definition.13.6.13}{Definition\nobreakspace 13.6.13\null }) making the square
\[
  \dg{146}{192.14136pt}{34.61673pt}{34.61673pt}
\]
commute.
\end{corollary}
\begin{proof}[prf:flfam-normal-boundary-bijection]
For $n=0$, both limits are singletons.
Assume $n\geq1$.
By \lk{theorem.13.8.11}{Theorem\nobreakspace 13.8.11\null } in dimension $n-\abs{J}$, $\operatorname{int}$ is a bijection at every $(J,\epsilon)\in\mathcal F_n$.
By \lk{section*.1542}{Proposition\nobreakspace 13.8.13\null \nobreakspace\textup{{\textup  {(ii)}}\null }} at the source of each nonidentity arrow, these bijections form an isomorphism from the diagram $(J,\epsilon)\mapsto\Norm_{n-\abs{J},k}^{\geq r_J}(P)$ onto the diagram of \lk{lemma.13.6.12}{Lemma\nobreakspace 13.6.12\null }, hence induce a bijection of limits.
The square commutes by the same item in dimension $n$.
\end{proof}

\begin{proposition}[Products of normal families with $D^1$]
\label{prop:flfam-normal-model-products}
Let $n,k\geq0$, $0\leq r\leq n$, let $P$ be a parameter polytope, and let $F\in\Norm_{n,k}^{\geq r}(P)$.
Then $F\times D^1\in\Norm_{n+1,k}^{\geq r+1}(P)$ (in the last spatial coordinate) and $\operatorname{int}(F\times D^1)=(\operatorname{int}F)\times\R$.
\end{proposition}
\begin{proof}[prf:flfam-normal-model-products]
Put $B=\DSt{k}\times P$, $E'=(\operatorname{int}F)\times\R\in\Past^{\geq r+1}(\FlagR{n+1}\times B)$ (\lk{lemma.13.6.14}{Lemma\nobreakspace 13.6.14\null }), and $H=\widehat{E'}\in\Norm_{n+1,k}^{\geq r+1}(P)$ (\lk{theorem.13.8.11}{Theorem\nobreakspace 13.8.11\null }).
Both $H$ and $F\times D^1$ refine the open faces and rows of $D^{n+1}\times B$, admit uniform facet collars (\lk{section*.1538}{Lemma\nobreakspace 13.8.10\null \nobreakspace\textup{{\textup  {(ii)}}\null }}), and share open-cube restriction $F^\circ\times(-1,1)$; hence \lk{lemma.13.8.9}{Lemma\nobreakspace 13.8.9\null } yields $F\times D^1=H\in\Norm_{n+1,k}^{\geq r+1}(P)$ and $\operatorname{int}(F\times D^1)=E'$.
\end{proof}

\begin{proposition}[Base change commutes with the normal model]
\label{prop:flfam-normal-model-base-change}
Let $n,k,\ell\geq0$, $0\leq r\leq n$, let $P,P'$ be parameter polytopes, let $g\colon\DSt{\ell}\times P'\to\DSt{k}\times P$ be a row-preserving PL map (\lk{definition.13.3.1}{Definition\nobreakspace 13.3.1\null }), and let $F\in\Norm_{n,k}^{\geq r}(P)$.
\begin{enumerate}[label=\textup{(\roman*)}]
  \item\ilb{item:flfam-normal-model-naturality-correspondence} One has $\operatorname{int}(g^*F)=g^*(\operatorname{int}F)$.
  \item\ilb{item:flfam-normal-model-base-change-normality} One has $g^*F\in\Norm_{n,\ell}^{\geq r}(P')$ if and only if $g^*(\operatorname{int}F)\in\Past^{\geq r}(\FlagR{n}\times\DSt{\ell}\times P')$.
\end{enumerate}
\end{proposition}
\begin{proof}[prf:flfam-normal-model-base-change]
Put $B=\DSt{k}\times P$ and $B'=\DSt{\ell}\times P'$.
Assertion~\lk{section*.1547}{\textup{{\textup  {(i)}}\null }} follows from \lk{section*.1384}{Lemma\nobreakspace 13.3.3\null \nobreakspace\textup{{\textup  {(iv)}}\null }}, which also gives the forward implication of~\lk{section*.1548}{\textup{{\textup  {(ii)}}\null }} via \lk{theorem.13.8.11}{Theorem\nobreakspace 13.8.11\null }.
Conversely, if $E''=g^*(\operatorname{int}F)\in\Past^{\geq r}(\FlagR{n}\times B')$, then $H=\widehat{E''}\in\Norm_{n,\ell}^{\geq r}(P')$ (\lk{theorem.13.8.11}{Theorem\nobreakspace 13.8.11\null }) and $g^*F$ coincide when $n=0$, and when $n\geq1$ both refine the open faces and rows of $D^n\times B'$, admit uniform facet collars (\lk{section*.1537}{Lemma\nobreakspace 13.8.10\null \nobreakspace\textup{{\textup  {(i)}}\null }}), and share open-cube restriction $(\varrho^n\times\id_{B'})_*E''$, so \lk{lemma.13.8.9}{Lemma\nobreakspace 13.8.9\null } yields $g^*F=H\in\Norm_{n,\ell}^{\geq r}(P')$.
\end{proof}

\section{Base change and the moduli spaces}\label{sec:flfam-base-change}

Base change along row-preserving PL maps (\lk{definition.13.3.1}{Definition\nobreakspace 13.3.1\null }, \lk{theorem.13.9.1}{Theorem\nobreakspace 13.9.1\null }) makes compact pasting families, boundary profiles, and escape families into bisimplicial sets (\lk{construction.13.9.2}{Construction\nobreakspace 13.9.2\null }).
Their realizations in the polytope direction are the simplicial spaces $\PastR{n}$, $\partial\PastR{n}$, and $\PastR[+]{n}$ (\lk{definition.13.9.5}{Definition\nobreakspace 13.9.5\null }).
The interior map identifies the bisimplicial sets of normal families and of normal boundary profiles with the first two (\lk{construction.13.9.3}{Construction\nobreakspace 13.9.3\null }, \lk{corollary.13.9.4}{Corollary\nobreakspace 13.9.4\null }).

\begin{theorem}[Row-preserving PL base change]
\label{thm:flfam-base-change}
Let $n,k,\ell\geq0$, $0\leq r\leq n$, let $P$ and $P'$ be parameter polytopes, and let $g\colon\DSt{\ell}\times P'\to\DSt{k}\times P$ be a row-preserving PL map (\lk{definition.13.3.1}{Definition\nobreakspace 13.3.1\null }).
\begin{enumerate}[label=\textup{(\roman*)}]
  \item\ilb{item:flfam-base-change-flagged-families} For every flagged-stratified family $E$ over $\DSt{k}\times P$ of dimension threshold $r$ (\lk{definition.13.2.25}{Definition\nobreakspace 13.2.25\null }, \lk{definition.13.2.13}{Definition\nobreakspace 13.2.13\null }), $g^*E$ is a flagged-stratified family over $\DSt{\ell}\times P'$ of dimension threshold $r$.
  \item\ilb{item:flfam-base-change-compact-pasting} Base change along $g$ maps $\Past^{\geq r}(\FlagR{n}\times\DSt{k}\times P)$ into $\Past^{\geq r}(\FlagR{n}\times\DSt{\ell}\times P')$.
  \item\ilb{item:flfam-base-change-escape} Base change along $g$ maps $\Past^+(\FlagR{n}\times\DSt{k}\times P)$ into $\Past^+(\FlagR{n}\times\DSt{\ell}\times P')$.
  \item\ilb{item:flfam-base-change-normal-families-collar-profiles} For every $F\in\Norm_{n,k}^{\geq r}(P)$, one has $g^*F\in\Norm_{n,\ell}^{\geq r}(P')$, with collar profiles $(g^*F)_J^\epsilon=g^*(F_J^\epsilon)$ when $n\geq1$.
\end{enumerate}
\end{theorem}
\begin{proof}[prf:flfam-base-change]
Write $B=\DSt{k}\times P$ and $B'=\DSt{\ell}\times P'$, let $j(m)\in\{0,\ldots,k\}$ be the row index with $g(B'_m)\subseteq B_{j(m)}$ for $B'_m=\Row_m^\ell\times P'$ ($0\leq m\leq\ell$), and put $\widetilde g=\id_{\R^n}\times g\colon\R^n\times B'\to\R^n\times B$.
Suppose $n=0$.
A flagged-stratified family over $B$ has row charts of spatial dimension $0$ (\lk{corollary.13.4.44}{Corollary\nobreakspace 13.4.44\null }), so its pieces are open in the connected rows (\lk{lemma.11.4.7}{Lemma\nobreakspace 11.4.7\null }, \lk{lemma.11.2.40}{Lemma\nobreakspace 11.2.40\null }), and it is the row partition of $B$.
Base change along $g$ carries it to the row partition of $B'$, which is flagged-stratified for the same reason, and all four assertions follow.
Assume $n\geq1$.

\emph{Step~1: compatible geometric triangulation and substituted row charts.}
For~\lk{section*.1550}{\textup{{\textup  {(i)}}\null }}, let $E$ be a flagged-stratified family over $B$ of threshold $r$, and write $\mathcal E'=g^*E$ (\lk{definition.13.3.2}{Definition\nobreakspace 13.3.2\null }).
Take a common refinement $(K,t)$ (\lk{section*.1240}{Lemma\nobreakspace 11.1.13\null \nobreakspace\textup{{\textup  {(i)}}\null }}) of a triangulation of $\R^n\times B$ compatible with $E$ (\lk{corollary.11.2.32}{Corollary\nobreakspace 11.2.32\null }) and a locally finite geometric triangulation of $\R^n\times B$ in ambient Euclidean coordinates (obtained by subdividing the product of unit grid cubes of $\R^n$ with a finite geometric triangulation of $B$, \lk{proposition.A.11.5}{Proposition\nobreakspace A.11.5\null }, \lk{proposition.A.11.13}{Proposition\nobreakspace A.11.13\null }, \lk{definition.11.1.22}{Definition\nobreakspace 11.1.22\null }).
Fix finite geometric triangulations of $B'$ and $B$ in ambient Euclidean coordinates; applying \lk{proposition.A.11.10}{Proposition\nobreakspace A.11.10\null } to $g\colon B'\to B$ (\lk{definition.11.1.7}{Definition\nobreakspace 11.1.7\null }, \lk{lemma.11.1.12}{Lemma\nobreakspace 11.1.12\null }) and refining the resulting domain triangulation via \lk{proposition.A.11.8}{Proposition\nobreakspace A.11.8\null } to contain all closed faces $\Delta^{[0,\ldots,m]}\times P'$ ($0\leq m\leq\ell$) as subcomplexes yields a finite geometric triangulation $(T',u')$ of $B'$ compatible with all $\Delta^{[0,\ldots,m]}\times P'$ on whose simplices $g$ is affine in ambient Euclidean coordinates.
Because every $t(\Delta^\sigma)$ ($\sigma\in K$) and $u'(\Delta^\tau)$ ($\tau\in T'$) is a Euclidean-affine simplex and $g$ is Euclidean-affine on each $u'(\Delta^\tau)$, the nonempty intersections $\widetilde g^{-1}(t(\Delta^\sigma))\cap(\R^n\times u'(\Delta^\tau))$ ($\sigma\in K$, $\tau\in T'$) are compact convex polyhedral cells forming a locally finite cell complex on $\R^n\times B'$ (\lk{lemma.11.1.5}{Lemma\nobreakspace 11.1.5\null }, \lk{proposition.A.11.5}{Proposition\nobreakspace A.11.5\null }).
Subdividing these cells without new vertices under a global total vertex order (\lk{proposition.A.11.13}{Proposition\nobreakspace A.11.13\null }) gives a locally finite triangulation of $\R^n\times B'$ whose open simplices each lie in a single row $B'_m$ and a single preimage $(\id_{\R^n}\times g_m)^{-1}(A)$ ($A\in E$), hence in a single connected component; thus $(\R^n\times B',\mathcal E')$ is a row-refining triangulated partition (\lk{definition.11.2.5}{Definition\nobreakspace 11.2.5\null }, \lk{notation.13.2.22}{Notation\nobreakspace 13.2.22\null }).

Fix $0\leq m\leq\ell$, put $j=j(m)$, and let $e'_0=(x_0,b'_0)\in C\in\mathcal E'_{B'_m}$, where $C$ lies in $(\id_{\R^n}\times g_m)^{-1}(A)$ for a stratum $A$ of $E_{B_j}$ of relative spatial dimension $b\geq r$.
Choose a row chart $\varphi\colon V\times\Cone(L)\xrightarrow{\cong}W$ of $E_{B_j}$ at $\widetilde g(e'_0)$ of spatial dimension $b$ (\lk{corollary.13.4.44}{Corollary\nobreakspace 13.4.44\null }, \lk{lemma.13.2.17}{Lemma\nobreakspace 13.2.17\null }, \lk{lemma.11.5.3}{Lemma\nobreakspace 11.5.3\null }).
Applying \lk{lemma.11.2.45}{Lemma\nobreakspace 11.2.45\null } to $\varphi$ along $\id_{\R^b}\times g_m\colon\R^b\times B'_m\to\R^b\times B_j$ and passing to the connected component $V'$ of $(\id_{\R^b}\times g_m)^{-1}(V)$ containing $(\last_b x_0,b'_0)$ yields a PL homeomorphism $\varphi'\colon V'\times\Cone(L)\xrightarrow{\cong}W'$ onto an open neighbourhood $W'$ of $e'_0$ in $\R^n\times B'_m$ satisfying $(\last_b,\pr_{B'_m})\circ\varphi'=\pr_{V'}$ and matching the product strata with $(\mathcal E'_{B'_m})|_{W'}$ (\lk{section*.1381}{Lemma\nobreakspace 13.3.3\null \nobreakspace\textup{{\textup  {(i)}}\null }}).
Its zero section $\varphi'(V'\times\{0\})=W'\cap(\id_{\R^n}\times g_m)^{-1}(A)$ is connected and contains $e'_0$, hence equals $C\cap W'$.
Thus $\varphi'$ is a row chart of $\mathcal E'_{B'_m}$ at $e'_0$ of spatial dimension $b\geq r$ (\lk{definition.13.2.16}{Definition\nobreakspace 13.2.16\null }).

\emph{Step~2: closed relative skeleta and conicality.}
For every $0\leq m\leq\ell$ and every piece $C$ of $\mathcal E'_{B'_m}$ contained in $\widetilde g^{-1}(A)$, where $A$ is a stratum of $E_{B_{j(m)}}$ of relative spatial dimension $b$, applying \lk{lemma.13.2.23}{Lemma\nobreakspace 13.2.23\null } and \lk{lemma.13.2.17}{Lemma\nobreakspace 13.2.17\null } to the substituted row charts of Step~1 gives $\dim C=b+m+\dim P'$, hence $a(C)=b\geq r$.
For $0\leq d<n$, the relative $d$-skeleton of $\mathcal E'$ (\lk{notation.13.2.22}{Notation\nobreakspace 13.2.22\null }) is therefore
\[
  (\mathcal E')^{\leq d}=\widetilde g^{-1}(E^{\leq d}),
\]
which is closed in $\R^n\times B'$ by \lk{lemma.13.4.46}{Lemma\nobreakspace 13.4.46\null } and continuity of $\widetilde g$.
For $d<0$ the relative skeleton is empty, and for $d\geq n$ it is all of $\R^n\times B'$.
Hence Step~1 makes $\mathcal E'$ a naive coordinate-flag row germ on $\R^n\times B'$ (\lk{definition.13.4.11}{Definition\nobreakspace 13.4.11\null }).
By \lk{theorem.13.4.40}{Theorem\nobreakspace 13.4.40\null }, $(\R^n\times B',\mathcal E')\in\PLStrat$, and the row charts of Step~1 make $\mathcal E'$ a flagged-stratified family over $B'$ of dimension threshold $r$ (\lk{corollary.13.4.44}{Corollary\nobreakspace 13.4.44\null }, \lk{definition.13.2.13}{Definition\nobreakspace 13.2.13\null }), proving~\lk{section*.1550}{\textup{{\textup  {(i)}}\null }}.

\emph{Step~3: Assertions~\lk{section*.1551}{\textup{{\textup  {(ii)}}\null }}--\lk{section*.1553}{\textup{{\textup  {(iv)}}\null }}.}
For~\lk{section*.1551}{\textup{{\textup  {(ii)}}\null }}, let $E\in\Past^{\geq r}(\FlagR{n}\times B)$ have end radius $R>0$.
For every $1\leq i\leq n$, $\epsilon\in\{-,+\}$, and $(x,w'),(x+te_i,w')\in\{\epsilon x_i>R\}\times B'_m$, the coordinate segment between them maps under $\widetilde g$ into a single stratum of $E$ by translation invariance on $\{\epsilon x_i>R\}\times B$, so its endpoints lie in the same connected component of the preimage; hence $R$ is an end radius of $g^*E$, and~\lk{section*.1550}{\textup{{\textup  {(i)}}\null }} with \lk{corollary.13.4.44}{Corollary\nobreakspace 13.4.44\null } proves~\lk{section*.1551}{\textup{{\textup  {(ii)}}\null }}.
For~\lk{section*.1552}{\textup{{\textup  {(iii)}}\null }}, assume $E\in\Past^+(\FlagR{n}\times B)$.
For every $w'\in B'$, the fibre $i_{w'}^*(g^*E)=i_{g(w')}^*E$ (\lk{section*.1384}{Lemma\nobreakspace 13.3.3\null \nobreakspace\textup{{\textup  {(iv)}}\null }}) is flag-compact (\lk{section*.1506}{Definition\nobreakspace 13.6.4\null \nobreakspace\textup{{\textup  {(1)}}\null }}).
Fix $0\leq m\leq\ell$ and $0\leq d\leq n-1$, and put $S'=B'_m$ and $S=B_{j(m)}$.
Because Step~2 preserves relative spatial dimensions on $S'$, we have
\[
  (g^*E)_{S'}^{\leq d}
  =\bigl\{(x,w')\in\R^n\times S':(x,g(w'))\in E_S^{\leq d}\bigr\}.
\]
For every compact $K\subseteq\R^d\times S'$, its image $K_0=(\id_{\R^d}\times g|_{S'})(K)\subseteq\R^d\times S$ is compact, so $L=(\last_d,\pr_S)^{-1}(K_0)\cap E_S^{\leq d}$ is compact (\lk{section*.1507}{Definition\nobreakspace 13.6.4\null \nobreakspace\textup{{\textup  {(2)}}\null }}).
Hence the preimage of $K$ under $(\last_d,\pr_{S'})$ on $(g^*E)_{S'}^{\leq d}$ is a closed subset of the compact set $\pr_{\R^n}(L)\times\pr_{S'}(K)$ (\lk{lemma.13.4.46}{Lemma\nobreakspace 13.4.46\null }), hence compact, proving~\lk{section*.1552}{\textup{{\textup  {(iii)}}\null }} (\lk{definition.13.6.4}{Definition\nobreakspace 13.6.4\null }, \lk{corollary.13.4.44}{Corollary\nobreakspace 13.4.44\null }).
Assertion~\lk{section*.1553}{\textup{{\textup  {(iv)}}\null }} follows from~\lk{section*.1551}{\textup{{\textup  {(ii)}}\null }}, \lk{proposition.13.8.18}{Proposition\nobreakspace 13.8.18\null }, and \lk{section*.1537}{Lemma\nobreakspace 13.8.10\null \nobreakspace\textup{{\textup  {(i)}}\null }}.
\end{proof}

\begin{construction}[Bisimplicial sets of pasting and escape families]
\label{con:flfam-bisimplicial-families}
Let $n\geq0$ and $0\leq r\leq n$.
For monotone maps $\alpha\colon[\ell]\to[k]$ and $\beta\colon[q]\to[p]$ in $\Delta$, base change along the row-preserving PL maps $\abs{\alpha}\times\abs{\beta}\colon\DSt{\ell}\times\Delta^q\to\DSt{k}\times\Delta^p$ (\lk{lemma.11.4.9}{Lemma\nobreakspace 11.4.9\null }, \lk{theorem.13.9.1}{Theorem\nobreakspace 13.9.1\null }) defines bisimplicial structures on the three bigraded sets
\[
  \Past^{\geq r}(\FlagR{n}\times\DSt{\bullet}\times\Delta^\bullet), \qquad
  \Past^+(\FlagR{n}\times\DSt{\bullet}\times\Delta^\bullet), \qquad
  \partial\Past^{\geq r}(\FlagR{n}\times\DSt{\bullet}\times\Delta^\bullet)
\]
(\lk{definition.13.6.2}{Definition\nobreakspace 13.6.2\null }, \lk{definition.13.6.4}{Definition\nobreakspace 13.6.4\null }, \lk{definition.13.6.13}{Definition\nobreakspace 13.6.13\null }).
\end{construction}

\begin{construction}[Bisimplicial sets of normal families]
\label{con:flfam-bisimplicial-normal}
Let $n\geq0$ and $0\leq r\leq n$.
Base change along the maps $\abs{\alpha}\times\abs{\beta}$ of \lk{construction.13.9.2}{Construction\nobreakspace 13.9.2\null } (\lk{theorem.13.9.1}{Theorem\nobreakspace 13.9.1\null }) defines bisimplicial structures on the bigraded sets $\Norm_{n,\bullet,\bullet}^{\geq r}$ and $\ProfOp_{n,\bullet,\bullet}^{\geq r}$ (\lk{definition.13.8.7}{Definition\nobreakspace 13.8.7\null }, \lk{definition.13.8.14}{Definition\nobreakspace 13.8.14\null }).
For fixed $k\geq0$, write $\Norm_{n,k}^{\geq r}=\Norm_{n,k,\bullet}^{\geq r}$ and $\ProfOp_{n,k}^{\geq r}=\ProfOp_{n,k,\bullet}^{\geq r}$ for the simplicial sets in the polytope direction, with $\Norm_{n,k}=\Norm_{n,k}^{\geq0}$ and $\ProfOp_{n,k}=\ProfOp_{n,k}^{\geq0}$.
\end{construction}

\begin{corollary}[Bisimplicial isomorphism of the normal model]
\label{cor:flfam-bisimplicial-model}
For every $n\geq0$ and $0\leq r\leq n$, in \lk{construction.13.9.2}{Construction\nobreakspace 13.9.2\null } and \lk{construction.13.9.3}{Construction\nobreakspace 13.9.3\null }, the interior map $\operatorname{int}$ defines isomorphisms of bisimplicial sets making the squares
\[
  \dg{147}{207.02744pt}{33.25693pt}{33.25693pt}
  \qquad
  \dg{148}{232.42377pt}{33.7368pt}{33.7368pt}
\]
commute.
\end{corollary}
\begin{proof}[prf:flfam-bisimplicial-model]
By \lk{lemma.11.4.9}{Lemma\nobreakspace 11.4.9\null }, \lk{theorem.13.9.1}{Theorem\nobreakspace 13.9.1\null }, and \lk{section*.1384}{Lemma\nobreakspace 13.3.3\null \nobreakspace\textup{{\textup  {(iv)}}\null }}, all five bigraded sets are bisimplicial sets with $(g_1\circ g_2)^*=g_2^*\circ g_1^*$, commuting with collar-profile and end restrictions.
The bisimplicial isomorphisms and commuting squares follow from \lk{theorem.13.8.11}{Theorem\nobreakspace 13.8.11\null }, \lk{corollary.13.8.16}{Corollary\nobreakspace 13.8.16\null }, \lk{proposition.13.8.17}{Proposition\nobreakspace 13.8.17\null }, and \lk{proposition.13.8.18}{Proposition\nobreakspace 13.8.18\null }.
\end{proof}

\begin{definition}[Moduli spaces of pasting diagrams]
\label{def:flfam-moduli-spaces}
For every $n,k\geq0$, define the spaces
\begin{equations*}[c]
  \PastR{n}_k=\abs[\big]{\Past(\FlagR{n}\times\DSt{k}\times\Delta^\bullet)},
  \qquad
  \partial\PastR{n}_k=\abs[\big]{\partial\Past(\FlagR{n}\times\DSt{k}\times\Delta^\bullet)},\\
  \PastR[+]{n}_k=\abs[\big]{\Past^+(\FlagR{n}\times\DSt{k}\times\Delta^\bullet)},
\end{equations*}
assembling into simplicial spaces $\PastR{n}$, $\partial\PastR{n}$, and $\PastR[+]{n}$ in $[k]\in\Delta^{\op}$ via the bisimplicial structure of \lk{construction.13.9.2}{Construction\nobreakspace 13.9.2\null }.
\end{definition}

\lk{theorem.13.11.21}{Theorem\nobreakspace 13.11.21\null } below and \lk{chapter.15}{Chapter\nobreakspace 15\null } establish the homotopy-theoretic properties of these simplicial spaces.

\section{External splittings, rescaling, and escape families}\label{sec:flfam-homotopy-constructibility}

Every compact pasting family is an escape family (\lk{theorem.13.10.4}{Theorem\nobreakspace 13.10.4\null }).

\begin{proposition}[External splitting over parameter polytopes]
\label{prop:flfam-external-splitting}
Let $n,k\geq0$, $0\leq r\leq n$, let $P$ be a parameter polytope, fix $p_*\in P$, and let $i_{p_*}\colon\DSt{k}\times\{p_*\}\hookrightarrow\DSt{k}\times P$ be the inclusion.
\begin{enumerate}[label=\textup{(\roman*)}]
  \item\ilb{item:flfam-external-splitting-normal-families} For every $F\in\Norm_{n,k}^{\geq r}(P)$, put $F_{p_*}=i_{p_*}^*F$.
  Then $F_{p_*}\in\Norm_{n,k}^{\geq r}(\{p_*\})$, and there exists a stratified PL isomorphism $G\colon F_{p_*}\times P\xrightarrow{\cong}F$ over $\DSt{k}\times P$ preserving each closed face of $D^n$ times $\DSt{k}\times P$ with $G(-,p_*)=\id_{F_{p_*}}$.
  \item\ilb{item:flfam-external-splitting-compact-pasting-families} For every $E\in\Past^{\geq r}(\FlagR{n}\times\DSt{k}\times P)$, putting $E_{p_*}=i_{p_*}^*E$, there exists a stratified PL isomorphism $E_{p_*}\times P\xrightarrow{\cong}E$ over $\DSt{k}\times P$ equal to the identity over $p_*$.
\end{enumerate}
\end{proposition}
\begin{proof}[prf:flfam-external-splitting]
For~\lk{section*.1556}{\textup{{\textup  {(i)}}\null }}, put $B=\DSt{k}\times P$ and $q=\pr_P$ on $D^n\times B$.
We apply \lk{definition.12.1.1}{Definition\nobreakspace 12.1.1\null } to $q=\pr_P$, the map $\pr_{\Delta^k}$, and the finitely many strata of $F$ and closed faces of $D^n$ times $B$, showing by induction on $n\geq0$ ($n=0$ is trivial) that $q$ has local products preserving $\pr_{\Delta^k}$ and these subsets.
For $n\geq1$ and $e_0=(x_0,t_0,p_0)\in D^n\times B$, we distinguish two cases.
\begin{enumerate}[label=\textup{(\alph*)}]
  \item Suppose $x_0\in\mathring D^n$.
  By \lk{section*.1533}{Definition\nobreakspace 13.8.7\null \nobreakspace\textup{{\textup  {(1)}}\null }} and \lk{section*.1466}{Lemma\nobreakspace 13.4.45\null \nobreakspace\textup{{\textup  {(i)}}\null }}, $F^\circ$ is a coordinate-flag row germ.
  Let $a$ be the relative spatial dimension of its stratum through $e_0$.
  Then \lk{section*.1457}{Theorem\nobreakspace 13.4.39\null \nobreakspace\textup{{\textup  {(i)}}\null }} yields $H\colon F'\times V\xrightarrow{\cong}F^\circ|_W$ over $V\subseteq\R^a\times P$ with $\pr_{\Delta^k}\circ H=\sigma\circ\pr_{F'}$, where $\sigma\colon F'\to\Delta^k$ is the directed-coordinate map supplied by the across-row product.
  Shrinking $V$ to $V_x\times J_P$ and absorbing $V_x$ gives a chart of $q$ over $J_P$.
  \item If $x_0\in\partial D^n$, let $J=\{i:\abs{x_{0,i}}=1\}$, $\epsilon_i=\operatorname{sgn}(x_{0,i})$, $\delta$ a collar width of $F$, and $\kappa_J^\epsilon(y_0,0)=x_0$.
  Then $F_J^\epsilon\in\Norm_{n-\abs{J},k}^{\geq r_J}(P)$ (\lk{section*.1542}{Proposition\nobreakspace 13.8.13\null \nobreakspace\textup{{\textup  {(ii)}}\null }}) has a local product at $(y_0,t_0,p_0)$ by the induction hypothesis.
  Since $(\kappa_J^\epsilon\times\id_B)^*F=F_J^\epsilon\times[0,\delta)_{\mathrm{st}}^J$ (\lk{lemma.13.8.8}{Lemma\nobreakspace 13.8.8\null }), the product of this chart with $\id_{[0,\delta)^J}$ is carried by $\kappa_J^\epsilon\times\id_B$ to a chart of $q$ at $e_0$ over $J_P$.
\end{enumerate}
By \lk{theorem.12.1.12}{Theorem\nobreakspace 12.1.12\null } with \lk{lemma.12.1.5}{Lemma\nobreakspace 12.1.5\null }, there is a PL homeomorphism $G\colon q^{-1}(p_*)\times P\xrightarrow{\cong}D^n\times B$ over $\Delta^k\times P$ with $G(e,p_*)=e$, preserving every stratum $S$ of $F$ and every closed face of $D^n$.
Connectedness of $S=G(S_{p_*}\times P)$ makes each $S_{p_*}=S\cap q^{-1}(p_*)$ nonempty and connected, so the slice partition equals $F_{p_*}=i_{p_*}^*F\in\Norm_{n,k}^{\geq r}(\{p_*\})$ (\lk{section*.1553}{Theorem\nobreakspace 13.9.1\null \nobreakspace\textup{{\textup  {(iv)}}\null }}), and $G\colon F_{p_*}\times P\xrightarrow{\cong}F$ is the desired stratified PL isomorphism.
Assertion~\lk{section*.1557}{\textup{{\textup  {(ii)}}\null }} is trivial for $n=0$, and for $n\geq1$ follows by applying~\lk{section*.1556}{\textup{{\textup  {(i)}}\null }} to $\widehat E$ (\lk{theorem.13.8.11}{Theorem\nobreakspace 13.8.11\null }) and conjugating $G|_{\mathring D^n\times B}$ by $\varrho^n\times\id_B$.
\end{proof}

\begin{corollary}[Rescaling isomorphism for normal families]
\label{cor:flfam-rescaling-subsumptions}
Let $n,k\geq0$, $0\leq r\leq n$, let $P$ be a parameter polytope, and let $1=\lambda_0\geq\lambda_1\geq\cdots\geq\lambda_k>0$ be weakly decreasing real weights, with affine rescaling $e_\lambda$ (\lk{construction.13.5.14}{Construction\nobreakspace 13.5.14\null }).
For every normal family $F\in\Norm_{n,k}^{\geq r}(P)$ (\lk{definition.13.8.7}{Definition\nobreakspace 13.8.7\null }), there exists a face-preserving stratified PL isomorphism
\[
  \mathcal J\colon F\xrightarrow{\;\cong\;}(e_\lambda\times\id_P)^*F
  \qquad\text{over }\DSt{k}\times P.
\]
\end{corollary}
\begin{proof}[prf:flfam-rescaling-subsumptions]
Write $j_s(t,p)=(t,p,s)$ for $s\in\{0,1\}$.
By \lk{section*.1495}{Lemma\nobreakspace 13.5.15\null \nobreakspace\textup{{\textup  {(i)}}\null }}, $b_\lambda\times\id_P\colon\DSt{k}\times(P\times[0,1])\to\DSt{k}\times P$ is a row-preserving PL map with $(b_\lambda\times\id_P)\circ j_0=\id_{\DSt{k}\times P}$ and $(b_\lambda\times\id_P)\circ j_1=e_\lambda\times\id_P$.
Hence $\mathcal E=(b_\lambda\times\id_P)^*F\in\Norm_{n,k}^{\geq r}(P\times[0,1])$ by \lk{section*.1553}{Theorem\nobreakspace 13.9.1\null \nobreakspace\textup{{\textup  {(iv)}}\null }}, with $j_0^*\mathcal E=F$ and $j_1^*\mathcal E=(e_\lambda\times\id_P)^*F$ (\lk{section*.1384}{Lemma\nobreakspace 13.3.3\null \nobreakspace\textup{{\textup  {(iv)}}\null }}).
Choose $p_*\in P$ (\lk{definition.11.2.39}{Definition\nobreakspace 11.2.39\null }) and apply \lk{section*.1556}{Proposition\nobreakspace 13.10.1\null \nobreakspace\textup{{\textup  {(i)}}\null }} at $(p_*,0)$ to obtain a face-preserving stratified PL isomorphism $G\colon\mathcal E_{(p_*,0)}\times(P\times[0,1])\xrightarrow{\cong}\mathcal E$ over $\DSt{k}\times P\times[0,1]$.
For $s\in\{0,1\}$, restriction of $G$ yields a face-preserving PL homeomorphism on the $s$-slice that matches the connected components of stratum intersections with the slice (\lk{definition.13.3.2}{Definition\nobreakspace 13.3.2\null }). By \lk{section*.1382}{Lemma\nobreakspace 13.3.3\null \nobreakspace\textup{{\textup  {(ii)}}\null }}, the restricted map is a stratified isomorphism $G_s\colon\mathcal E_{(p_*,0)}\times P\xrightarrow{\cong}j_s^*\mathcal E$.
Take $\mathcal J=G_1\circ G_0^{-1}$.
\end{proof}

\begin{proposition}[Global skeletal properness of compact pasting families]
\label{prop:flfam-global-skeletal-properness}
Let $n\geq1$, $k\geq0$, let $P$ be a parameter polytope, put $B=\DSt{k}\times P$, and let $E\in\Past(\FlagR{n}\times B)$ have end radius $R>0$ (\lk{definition.13.6.2}{Definition\nobreakspace 13.6.2\null }).
For every $0\leq d\leq n$, the projection $\pi_d=(\last_d,\pr_B)\colon E^{\leq d}\to\R^d\times B$ (\lk{notation.13.2.14}{Notation\nobreakspace 13.2.14\null }) is proper.
\end{proposition}
\begin{proof}[prf:flfam-global-skeletal-properness]
By \lk{corollary.13.4.44}{Corollary\nobreakspace 13.4.44\null } and \lk{lemma.13.4.46}{Lemma\nobreakspace 13.4.46\null }, $E^{\leq d}$ is closed in $\R^n\times B$.
Every stratum of $E$ over every row of relative spatial dimension $d'\leq d$ lies in $\{x\in\R^n:\abs{x_j}\leq R\text{ for all }1\leq j\leq n-d'\}\times B$ (\lk{section*.1514}{Lemma\nobreakspace 13.6.10\null \nobreakspace\textup{{\textup  {(i)}}\null }}), so $E^{\leq d}\subseteq[-R,R]^{n-d}\times\R^d\times B$.
For every compact $K\subseteq\R^d\times B$, the preimage $\pi_d^{-1}(K)=E^{\leq d}\cap([-R,R]^{n-d}\times K)$ is closed in the compact set $[-R,R]^{n-d}\times K$, hence is compact.
\end{proof}

\begin{theorem}[Compact pasting families are escape families]
\label{thm:flfam-compact-hc}
For every $n,k\geq0$ and every parameter polytope $P$, every compact pasting family over $\DSt{k}\times P$ (\lk{definition.13.6.2}{Definition\nobreakspace 13.6.2\null }) is an escape family (\lk{definition.13.6.4}{Definition\nobreakspace 13.6.4\null }):
\[
  \Past(\FlagR{n}\times\DSt{k}\times P)\subseteq\Past^+(\FlagR{n}\times\DSt{k}\times P).
\]
\end{theorem}
\begin{proof}[prf:flfam-compact-hc]
Put $B=\DSt{k}\times P$.
For $n=0$, both sets consist of the row partition of $B$.
Assume $n\geq1$ and let $E\in\Past(\FlagR{n}\times B)$.
For every $b\in B$, \lk{section*.1551}{Theorem\nobreakspace 13.9.1\null \nobreakspace\textup{{\textup  {(ii)}}\null }} along $i_b\colon\{\bullet\}\to B$ gives $i_b^*E\in\Past(\FlagR{n})$, verifying \lk{section*.1506}{Definition\nobreakspace 13.6.4\null \nobreakspace\textup{{\textup  {(1)}}\null }}.
For every row $S$ of $B$ and every $0\leq d\leq n-1$, the projection $(\last_d,\pr_S)\colon E_S^{\leq d}\to\R^d\times S$ is the restriction of the proper map $\pi_d\colon E^{\leq d}\to\R^d\times B$ of \lk{proposition.13.10.3}{Proposition\nobreakspace 13.10.3\null } to $\pi_d^{-1}(\R^d\times S)=E_S^{\leq d}$, hence is proper.
This verifies \lk{section*.1507}{Definition\nobreakspace 13.6.4\null \nobreakspace\textup{{\textup  {(2)}}\null }}, so $E\in\Past^+(\FlagR{n}\times B)$.
\end{proof}

\begin{proposition}[Minimal strata reach every initial fibre]
\label{prop:flfam-minimal-strata-initial}
Let $n\geq1$, $k\geq0$, let $P$ be a parameter polytope, put $B=\DSt{k}\times P$, and let $E\in\Past(\FlagR{n}\times B)$ (\lk{definition.13.6.2}{Definition\nobreakspace 13.6.2\null }).
Let $m\in\{0,\ldots,n\}$ be the least relative spatial dimension of a stratum of $E$, and write $\pi_m=(\last_m,\pr_B)\colon E^{\leq m}\to\R^m\times B$ (\lk{notation.13.2.14}{Notation\nobreakspace 13.2.14\null }).
\begin{enumerate}[label=\textup{(\roman*)}]
  \item\ilb{item:flfam-minimal-strata-initial-covering} For every row $S$ of $B$ with $E_S^{\leq m}\neq\varnothing$, the restriction $\pi_m|_{E_S^{\leq m}}\colon E_S^{\leq m}\to\R^m\times S$ is a proper surjective local homeomorphism.
  \item\ilb{item:flfam-minimal-strata-initial-vertex} For every $p\in P$, the fibre $i_{(e_0,p)}^*E$ (\lk{definition.13.2.9}{Definition\nobreakspace 13.2.9\null }) has a stratum of dimension $m$ and no stratum of smaller dimension.
  \item\ilb{item:flfam-minimal-strata-initial-threshold} For every $0\leq d\leq n$ and every $p\in P$, one has $E\in\Past^{\geq d}(\FlagR{n}\times B)$ if and only if $i_{(e_0,p)}^*E\in\Past^{\geq d}(\FlagR{n})$, and if and only if $e_0^*E\in\Past^{\geq d}(\FlagR{n}\times P)$.
\end{enumerate}
\end{proposition}
\begin{proof}[prf:flfam-minimal-strata-initial]
\emph{Assertion~\lk{section*.1562}{\textup{{\textup  {(i)}}\null }}.}
Every point $e\in E_S^{\leq m}$ lies in a stratum of relative spatial dimension $m$, and $E_S^{\geq m}=E_S$.
By \lk{corollary.13.4.44}{Corollary\nobreakspace 13.4.44\null } and \lk{proposition.13.4.48}{Proposition\nobreakspace 13.4.48\null }, $E$ satisfies open-skeleton submersion (\lk{definition.13.2.18}{Definition\nobreakspace 13.2.18\null }), so there exist an open neighbourhood $O\subseteq E_S$ of $e$, a connected relatively open $V\subseteq\R^m\times S$, an object $F\in\plStrat$, and a stratified PL isomorphism $\varphi\colon V\times F\xrightarrow{\cong}E_S|_O$ with $(\last_m,\pr_B)\circ\varphi=\pr_V$.
Every stratum $V\times T$ of $V\times F$ has relative spatial dimension $m+\dim T$, so $\varphi^{-1}(E_S^{\leq m}\cap O)=V\times F^{(0)}$, where $F^{(0)}$ is the union of the $0$-dimensional strata of $F$, which is discrete by local finiteness (\lk{definition.11.2.11}{Definition\nobreakspace 11.2.11\null }).
Writing $e=\varphi(v,f)$, the set $\varphi(V\times\{f\})$ is an open neighbourhood of $e$ in $E_S^{\leq m}$ mapped homeomorphically onto $V$ by $\pi_m$; thus $\pi_m|_{E_S^{\leq m}}$ is a local homeomorphism and its image is open in $\R^m\times S$.
For every compact $K\subseteq\R^m\times S$, the preimage of $K$ in $E_S^{\leq m}$ equals $\pi_m^{-1}(K)\subseteq E^{\leq m}$, which is compact by \lk{proposition.13.10.3}{Proposition\nobreakspace 13.10.3\null }; hence $\pi_m|_{E_S^{\leq m}}$ is proper.
Because $\R^m\times S$ is locally compact Hausdorff, if $z\in\overline{\pi_m(E_S^{\leq m})}$ and $K\subseteq\R^m\times S$ is a compact neighbourhood of $z$, then $\pi_m(E_S^{\leq m})\cap K=\pi_m(\pi_m^{-1}(K)\cap E_S^{\leq m})$ is compact, hence closed, and contains $z$; thus $\pi_m(E_S^{\leq m})$ is closed in $\R^m\times S$.
Because $S=\Row_j^k\times P$ is convex and $E_S^{\leq m}\neq\varnothing$, the image equals all of the connected space $\R^m\times S$.

\emph{Assertion~\lk{section*.1563}{\textup{{\textup  {(ii)}}\null }}.}
Choose a row $S$ of $B$ meeting the projection of a stratum of $E$ of relative spatial dimension $m$.
By \lk{proposition.13.10.3}{Proposition\nobreakspace 13.10.3\null }, $\pi_m\colon E^{\leq m}\to\R^m\times B$ is proper into the locally compact Hausdorff space $\R^m\times B$, so the same compact-neighbourhood check shows that $\pi_m(E^{\leq m})$ is closed in $\R^m\times B$.
By~\lk{section*.1562}{\textup{{\textup  {(i)}}\null }}, $\pi_m(E^{\leq m})$ contains $\R^m\times S$, so it contains $\R^m\times\overline S\supseteq\R^m\times\{e_0\}\times P$ because $e_0$ lies in the closure of every row of $\DSt{k}$.
Hence for every $p\in P$, there exists $x\in\R^n$ such that $(x,e_0,p)$ lies in a stratum $A_0$ of $E$ over $\{e_0\}\times P$ of relative spatial dimension $m$.
By \lk{lemma.13.4.47}{Lemma\nobreakspace 13.4.47\null } at $b=(e_0,p)$, every connected component of $A\cap(\R^n\times\{(e_0,p)\})$ for a stratum $A$ over $\{e_0\}\times P$ has dimension equal to the relative spatial dimension of $A$; thus $i_{(e_0,p)}^*E$ has a stratum of dimension $m$ and no stratum of smaller dimension.

\emph{Assertion~\lk{section*.1564}{\textup{{\textup  {(iii)}}\null }}.}
Fix $0\leq d\leq n$ and $p\in P$.
By~\lk{section*.1563}{\textup{{\textup  {(ii)}}\null }}, $E$ and $i_{(e_0,p)}^*E$ share the same least stratum dimension $m$ (relative and absolute, respectively), giving the first equivalence.
The family $e_0^*E\in\Past(\FlagR{n}\times P)$ (\lk{section*.1551}{Theorem\nobreakspace 13.9.1\null \nobreakspace\textup{{\textup  {(ii)}}\null }}) has fibre $i_{(e_0,p)}^*E$ over $p$ (\lk{section*.1384}{Lemma\nobreakspace 13.3.3\null \nobreakspace\textup{{\textup  {(iv)}}\null }}), so applying the first equivalence to $e_0^*E$ with $k=0$ gives the second.
\end{proof}

\begin{lemma}[Dimension thresholds are unions of components]
\label{lem:flfam-no-emergence}
Let $n\geq1$, $k\geq0$, $0\leq d\leq n$, and let $P$ be a parameter polytope.
\begin{enumerate}[label=\textup{(\roman*)}]
  \item\ilb{item:flfam-no-emergence-dimension-thresholds-form-unions-components} The simplicial subset $\Norm_{n,k}^{\geq d}\subseteq\Norm_{n,k}$ is a union of connected components.
  \item\ilb{item:flfam-no-emergence-initial-row-detects-dimension-threshold} For every $F\in\Norm_{n,k}(P)$, one has $F\in\Norm_{n,k}^{\geq d}(P)$ if and only if $e_0^*F\in\Norm_{n,0}^{\geq d}(P)$, and if and only if $e_j^*F\in\Norm_{n,0}^{\geq d}(P)$ for all $0\leq j\leq k$.
\end{enumerate}
\end{lemma}
\begin{proof}[prf:flfam-no-emergence]
Let $F\in\Norm_{n,k}(P)$ and put $E=\operatorname{int}F$.
By \lk{theorem.13.8.11}{Theorem\nobreakspace 13.8.11\null } at thresholds $0$ and $d$, we have $F\in\Norm_{n,k}^{\geq d}(P)$ if and only if $E\in\Past^{\geq d}(\FlagR{n}\times\DSt{k}\times P)$.
By \lk{section*.1547}{Proposition\nobreakspace 13.8.18\null \nobreakspace\textup{{\textup  {(i)}}\null }} at threshold $0$ along $e_j\times\id_P$ ($0\leq j\leq k$), we have $\operatorname{int}(e_j^*F)=e_j^*E$.
The same theorem therefore gives $e_j^*F\in\Norm_{n,0}^{\geq d}(P)$ if and only if $e_j^*E\in\Past^{\geq d}(\FlagR{n}\times P)$.
Applying \lk{section*.1564}{Proposition\nobreakspace 13.10.5\null \nobreakspace\textup{{\textup  {(iii)}}\null }} together with \lk{section*.1553}{Theorem\nobreakspace 13.9.1\null \nobreakspace\textup{{\textup  {(iv)}}\null }} yields~\lk{section*.1567}{\textup{{\textup  {(ii)}}\null }}.

For~\lk{section*.1566}{\textup{{\textup  {(i)}}\null }}, take $P=\Delta^p$ and fix a vertex $v$ of $\Delta^p$.
Let $g_v\colon\DSt{k}\to\DSt{k}\times\Delta^p$, $t\mapsto(t,v)$, so the vertex family is $F_v=g_v^*F$ and $E_v=g_v^*E$.
By \lk{section*.1547}{Proposition\nobreakspace 13.8.18\null \nobreakspace\textup{{\textup  {(i)}}\null }} at threshold $0$ along $g_v$, we have $\operatorname{int}(F_v)=E_v$, so \lk{theorem.13.8.11}{Theorem\nobreakspace 13.8.11\null } gives $F_v\in\Norm_{n,k,0}^{\geq d}$ if and only if $E_v\in\Past^{\geq d}(\FlagR{n}\times\DSt{k})$.
Since $E$ and $E_v$ share the initial fibre $i_{(e_0,v)}^*E$ (\lk{section*.1384}{Lemma\nobreakspace 13.3.3\null \nobreakspace\textup{{\textup  {(iv)}}\null }}), applying \lk{section*.1564}{Proposition\nobreakspace 13.10.5\null \nobreakspace\textup{{\textup  {(iii)}}\null }} to both shows that $F\in\Norm_{n,k,p}^{\geq d}$ if and only if $F_v\in\Norm_{n,k,0}^{\geq d}$.
Because this holds for every vertex $v$ of $\Delta^p$, the simplicial subset $\Norm_{n,k}^{\geq d}\subseteq\Norm_{n,k}$ is a union of connected components.
\end{proof}

\needspace{5\baselineskip}
\section{The boundary Kan fibration}\label{sec:flfam-boundary-kan}

The boundary map $\partial\colon\Norm_{n,k}^{\geq r}\to\ProfOp_{n,k}^{\geq r}$ is a Kan fibration between Kan complexes (\lk{theorem.13.11.21}{Theorem\nobreakspace 13.11.21\null }).
Horns are filled by pulling back along the horn retraction $\operatorname{ret}\colon\Delta^p\to\abs{\Lambda_i^p}$ (\lk{lemma.13.11.6}{Lemma\nobreakspace 13.11.6\null }, \lk{lemma.13.11.8}{Lemma\nobreakspace 13.11.8\null }).
Boundary conditions are then corrected by the boundary motion of \lk{lemma.13.11.17}{Lemma\nobreakspace 13.11.17\null }.

\begin{definition}[Constant restrictions along directed maps]
\label{def:flfam-external-constant}
Let $k,k'\geq0$, let $M\subseteq\R^n$, let $Y$ be a polyhedron, and let $\alpha\colon\DSt{k'}\to\DSt{k}$ be a row-preserving PL map.
A partition $E$ of $M\times\DSt{k}\times Y$ refining the rows of $\DSt{k}\times Y$ is \emph{constant along $\alpha$ with value $E'$}, for a partition $E'$ of $M\times\DSt{k'}$, if
\[
  (\alpha\times\id_Y)^*E=E'\times Y,
\]
where the rowwise base change $(\alpha\times\id_Y)^*E$ is formed as in \lk{definition.13.3.2}{Definition\nobreakspace 13.3.2\null } and \lk{definition.13.2.9}{Definition\nobreakspace 13.2.9\null } with $Y$ in place of $P$ and $P'$.
A tuple $(E_J^\epsilon)_{(J,\epsilon)}$ of such partitions, such as a normal boundary profile in $\ProfOp_{n,k}^{\geq r}(Y)$ when $Y$ is a parameter polytope (\lk{definition.13.8.14}{Definition\nobreakspace 13.8.14\null }), is \emph{constant along $\alpha$ with value $(E_J'^\epsilon)_{(J,\epsilon)}$} if every $E_J^\epsilon$ is constant along $\alpha$ with value $E_J'^\epsilon$.
\end{definition}

\begin{definition}[Directed suffix inclusions]
\label{def:flfam-directed-faces}
For $0\leq k'\leq k$, the \emph{directed suffix inclusion} $\DSt{k'}\to\DSt{k}$ is the affine row-preserving PL map $\abs{\delta}\colon\DSt{k'}\to\DSt{k}$ (\lk{definition.11.4.4}{Definition\nobreakspace 11.4.4\null }, \lk{lemma.11.4.9}{Lemma\nobreakspace 11.4.9\null }) associated to the injective monotone map $\delta\colon[k']\to[k]$, $i\mapsto k-k'+i$, whose image is the tail face $\Delta^{[k-k',k]}$.
\end{definition}

\begin{construction}[The horn retraction]
\label{con:flfam-horn-retraction}
Let $p\geq1$ and $0\leq i\leq p$.
Set $K=\abs{\Lambda_i^p}=\bigcup_{j\neq i}F_j$, where $F_j=\{q\in\Delta^p:q_j=0\}$.
Define the \emph{deformation homotopy} $h\colon\Delta^p\times[0,1]\to\Delta^p$ and the \emph{horn retraction} $\operatorname{ret}\colon\Delta^p\to K$ by
\begin{equations*}[c]
  \mu(q)=\min_{j\neq i}q_j,
  \qquad
  v(q,s)=\max\bigl\{\mu(q)-s,\,0\bigr\},\\
  h(q,s)_j=q_j-v(q,s)\quad(j\neq i),
  \qquad
  h(q,s)_i=q_i+p\,v(q,s),
  \qquad
  \operatorname{ret}(q)=h(q,0).
\end{equations*}
For every nonempty $S\subseteq\{0,\ldots,p\}\setminus\{i\}$, define the \emph{sub-horn retraction} $\operatorname{ret}_S\colon\Delta^p\to\bigcup_{j\in S}F_j$ by $m_S(q)=\min_{j\in S}q_j$ and
\[
  \operatorname{ret}_S(q)_j=q_j-m_S(q)\quad(j\in S),
  \qquad
  \operatorname{ret}_S(q)_i=q_i+\abs{S}\,m_S(q),
  \qquad
  \operatorname{ret}_S(q)_\ell=q_\ell\quad(\ell\notin S\cup\{i\}).
\]
\end{construction}

\begin{lemma}[The horn retraction is a deformation retraction]
\label{lem:flfam-horn-retraction}
The maps $h$, $\operatorname{ret}$, and $\operatorname{ret}_S$ ($\varnothing\neq S\subseteq\{0,\ldots,p\}\setminus\{i\}$) of \lk{construction.13.11.3}{Construction\nobreakspace 13.11.3\null } are PL and take values in $\Delta^p$, $K$, and $\bigcup_{j\in S}F_j$, respectively.
Each $\operatorname{ret}_S$ restricts to the identity on $\bigcup_{j\in S}F_j$ and preserves every facet $F_\ell$ with $\ell\notin S\cup\{i\}$, with $\operatorname{ret}=\operatorname{ret}_{\{0,\ldots,p\}\setminus\{i\}}$.
Moreover, $h(-,0)=\operatorname{ret}$, $h(-,1)=\id_{\Delta^p}$, and $h(q,s)=q$ for all $(q,s)\in K\times[0,1]$.
\end{lemma}
\begin{proof}[prf:flfam-horn-retraction]
Since $0\leq\mu(q)\leq1/p\leq1$, we have $0\leq v(q,s)\leq\mu(q)\leq q_j$ ($j\neq i$), $v(q,0)=\mu(q)$, $v(q,1)=0$, and $v(q,s)=0$ on $K\times[0,1]$.
The coordinates of $h(q,s)$ are therefore nonnegative and sum to $1$, and $\operatorname{ret}(q)_j=0$ for every $j\neq i$ with $q_j=\mu(q)$, so $\operatorname{ret}(q)\in K$.
Likewise, for every nonempty $S\subseteq\{0,\ldots,p\}\setminus\{i\}$, $0\leq m_S(q)\leq q_j$ ($j\in S$), so the coordinates of $\operatorname{ret}_S(q)$ are nonnegative and sum to $1$, $\operatorname{ret}_S(q)_j=0$ whenever $j\in S$ achieves $m_S(q)$, $m_S(q)=0$ on $\bigcup_{j\in S}F_j$, and $\operatorname{ret}_S(q)_\ell=q_\ell$ for $\ell\notin S\cup\{i\}$, with $\operatorname{ret}_{\{0,\ldots,p\}\setminus\{i\}}=\operatorname{ret}$.
The maps $h$, $\operatorname{ret}$, and $\operatorname{ret}_S$ are PL (\lk{proposition.A.11.2}{Proposition\nobreakspace A.11.2\null }), and the remaining identities follow from the values of $v$.
\end{proof}

\begin{hypothesis}[Split horn data]
\label{hyp:flfam-split-horn}
Let $n\geq1$, $k\geq0$, $0\leq r\leq n$, $p\geq1$, and $0\leq i\leq p$, let $(M,M^\circ)$ be either $(D^n,\mathring D^n)$ or $(\R^n,\R^n)$, and let $K$ and $F_j$ be as in \lk{construction.13.11.3}{Construction\nobreakspace 13.11.3\null }.
Let $\{E_{F_j}\}_{j\neq i}$ be partitions of $M\times\DSt{k}\times F_j$ such that $E_{F_j}$ and $E_{F_{j'}}$ agree over $F_j\cap F_{j'}$, with common fibre $E_*=E_{F_j}|_{M\times\DSt{k}\times\{e_i\}}\in\PLStrat$, such that for every $j\neq i$:
\begin{enumerate}[label=\textup{(\arabic*)}]
  \item\ilb{item:flfam-split-horn-compatible-row-face-stratifications} $E_{F_j}\in\PLStrat$ refines the rows of $\DSt{k}\times F_j$, and the signed cubical faces of $D^n$ when $M=D^n$;
  \item\ilb{item:flfam-split-horn-flagged-faces} $(E_{F_j})|_{M^\circ\times\DSt{k}\times F_j}$ is flagged-stratified (\lk{definition.13.2.25}{Definition\nobreakspace 13.2.25\null }) with dimension threshold $r$;
  \item\ilb{item:flfam-split-horn-split-facets} there is a stratified PL isomorphism $G_j\colon E_*\times F_j\xrightarrow{\cong}E_{F_j}$ over $\DSt{k}\times F_j$ with $G_j|_{E_*\times\{e_i\}}=\id_{E_*}$, preserving every signed cubical face of $D^n$ when $M=D^n$.
\end{enumerate}
For each $S_*\in E_*$, set $S_K=\bigcup_{j\neq i}G_j(S_*\times F_j)\subseteq M\times\DSt{k}\times K$, and write $E_K=\{S_K:S_*\in E_*\}$.
\end{hypothesis}

\begin{lemma}[Horn-retraction trivialization and naturality]
\label{lem:flfam-horn-trivialization}
Assume \lk{hypothesis.13.11.5}{Hypothesis\nobreakspace 13.11.5\null }, and let $\operatorname{ret}\colon\Delta^p\to K$ be the horn retraction (\lk{construction.13.11.3}{Construction\nobreakspace 13.11.3\null }).
\begin{enumerate}[label=\textup{(\roman*)}]
  \item\ilb{item:flfam-horn-trivialization-extension} The sets $S_K$ ($S_*\in E_*$) partition $M\times\DSt{k}\times K$ compatibly with every $E_{F_j}$.
  Putting $E^{\operatorname{ret}}=(\id_{M\times\DSt{k}}\times\operatorname{ret})^*E_K$ (\lk{definition.13.2.9}{Definition\nobreakspace 13.2.9\null }), we have $E^{\operatorname{ret}}\in\PLStrat$, refining the rows of $\DSt{k}\times\Delta^p$ (and the signed cubical faces of $D^n$ when $M=D^n$) and extending $E_K$, and there exists a stratified PL isomorphism $G^{\operatorname{ret}}\colon E_*\times\Delta^p\xrightarrow{\cong}E^{\operatorname{ret}}$ over $\DSt{k}\times\Delta^p$ (face-preserving when $M=D^n$) equal to $\id_{E_*}$ over $e_i$.
  \item\ilb{item:flfam-horn-trivialization-naturality} For every $(t,q)\in\DSt{k}\times\Delta^p$, we have $i_{(t,q)}^*E^{\operatorname{ret}}=i_{(t,\operatorname{ret}(q))}^*E_K$.
  Forming $E^{\operatorname{ret}}$ commutes with base change along every row-preserving PL map $\alpha\colon\DSt{\ell}\to\DSt{k}$ and with every collar insertion $\kappa_J^\epsilon$ when $M=D^n$.
  For every partition $E'$ of $M\times\DSt{\ell}$,
  \[
    (\alpha\times\id_K)^*E_K=E'\times K
    \implies
    (\alpha\times\id_{\Delta^p})^*E^{\operatorname{ret}}=E'\times\Delta^p.
  \]
\end{enumerate}
\end{lemma}
\begin{proof}[prf:flfam-horn-trivialization]
Put $X=M\times\DSt{k}$.
For a map $H$ over a parameter space write $H(x,q)=(H_q(x),q)$, and for $S_*\in E_*$ and $q\in K$ put $S_K(q)=\{x\in X:(x,q)\in S_K\}$.

\emph{Step~1: the partition $E_K$.}
Let $j,h\neq i$ and put $C=F_j\cap F_h$, a convex set containing $e_i$.
For every $S_*\in E_*$, the set $G_j(S_*\times C)$ is connected and is the intersection of the stratum $G_j(S_*\times F_j)$ with $X\times C$, so it is the piece of $E_{F_j}|_{X\times C}$ containing $S_*\times\{e_i\}$.
In the same way, $G_h(S_*\times C)$ is the piece of $E_{F_h}|_{X\times C}$ containing $S_*\times\{e_i\}$.
The two restrictions agree, so $G_j(S_*\times C)=G_h(S_*\times C)$.
Consequently
\begin{equation}\label{eq:flfam-horn-facet-pieces}
  S_K\cap(X\times F_j)=G_j(S_*\times F_j)
  \qquad(j\neq i,\ S_*\in E_*),
\end{equation}
and the sets $S_K$ partition $X\times K$ compatibly with every $E_{F_j}$.
Each $S_K$ is connected, because the connected sets $G_j(S_*\times F_j)$ all contain $S_*\times\{e_i\}$.

\emph{Step~2: a trivialization over the horn.}
We construct a PL automorphism $H$ of $X\times K$ over $\DSt{k}\times K$ that is the identity over $e_i$, preserves every signed cubical face when $M=D^n$, and satisfies $H(S_*\times K)=S_K$ for every $S_*\in E_*$.
Start with $H=\id_{X\times K}$ and treat the facets $F_j$ ($j\neq i$) one after the other, so that after each step
\[
  H_q(S_*)=S_K(q)
  \qquad(S_*\in E_*)
\]
for every $q$ in a treated facet.
For the next facet $F_j$, the sub-horn retraction restricts to a PL retraction $r_j=\operatorname{ret}_{\{j\}}|_K\colon K\to F_j$ that maps every treated facet $F_h$ into $F_j\cap F_h$ (\lk{lemma.13.11.4}{Lemma\nobreakspace 13.11.4\null }).
By \lk{corollary.13.5.13}{Corollary\nobreakspace 13.5.13\null }, applied to $H$ and $G_j$ over $\DSt{k}$ with distinguished subset $\varnothing$, the slices
\[
  H'_q=H_q\circ H_{r_j(q)}^{-1}\circ G_{j,r_j(q)}
  \qquad(q\in K)
\]
define a PL automorphism $H'$ of $X\times K$ over $\DSt{k}\times K$, and each factor preserves every signed cubical face when $M=D^n$.
Over $F_j$ we have $H'=G_j$, so $H'_{e_i}=\id_X$, and the required equality holds there by~\lk{equation.13.1}{Equation\nobreakspace 13.1\null }.
If $q$ lies in a treated facet $F_h$, then $u=r_j(q)\in F_h\cap F_j$ and $H_u(S_*)=S_K(u)=G_{j,u}(S_*)$.
Hence $H_u^{-1}\circ G_{j,u}$ preserves $S_*$, and $H'_q(S_*)=H_q(S_*)=S_K(q)$.
Replace $H$ by $H'$.
After all $p$ facets are treated, $H(S_*\times K)=S_K$ for every $S_*\in E_*$.

\emph{Step~3: pulling back along $\operatorname{ret}$ proves~\lk{section*.1573}{\textup{{\textup  {(i)}}\null }}.}
Put $\rho=\id_X\times\operatorname{ret}\colon X\times\Delta^p\to X\times K$, where $\operatorname{ret}$ is a PL retraction (\lk{lemma.13.11.4}{Lemma\nobreakspace 13.11.4\null }).
By \lk{lemma.13.5.12}{Lemma\nobreakspace 13.5.12\null }, the slices $G^{\operatorname{ret}}_q=H_{\operatorname{ret}(q)}$ define a PL automorphism $G^{\operatorname{ret}}$ of $X\times\Delta^p$ over $\DSt{k}\times\Delta^p$ with $G^{\operatorname{ret}}(S_*\times\Delta^p)=\rho^{-1}(S_K)$ for every $S_*\in E_*$.
It is the identity over $e_i$ and preserves every signed cubical face when $M=D^n$.
The strata $S_*\times\Delta^p$ of $E_*\times\Delta^p\in\PLStrat$ (\lk{lemma.11.2.40}{Lemma\nobreakspace 11.2.40\null }) are connected, so the sets $\rho^{-1}(S_K)$ are connected and form the partition $E^{\operatorname{ret}}=\rho^*E_K$.
Hence $E^{\operatorname{ret}}\in\PLStrat$ and $G^{\operatorname{ret}}\colon E_*\times\Delta^p\xrightarrow{\cong}E^{\operatorname{ret}}$ is a stratified PL isomorphism (\lk{section*.1383}{Lemma\nobreakspace 13.3.3\null \nobreakspace\textup{{\textup  {(iii)}}\null }}).
The partition $E_*$ refines the rows, and the signed cubical faces when $M=D^n$, so $E^{\operatorname{ret}}$ does as well.
It extends $E_K$, because $\operatorname{ret}|_K=\id_K$ and every $S_K$ is connected.

\emph{Step~4: naturality proves~\lk{section*.1574}{\textup{{\textup  {(ii)}}\null }}.}
We have $\rho\circ i_{(t,q)}=i_{(t,\operatorname{ret}(q))}$, and $\rho$ commutes with the collar insertions $\kappa_J^\epsilon$, which act only on $D^n$.
The fibre formula and the commutation with $\kappa_J^\epsilon$ therefore follow from \lk{section*.1381}{Lemma\nobreakspace 13.3.3\null \nobreakspace\textup{{\textup  {(i)}}\null }}.
Let $\alpha\colon\DSt{\ell}\to\DSt{k}$ be a row-preserving PL map.
On each row $\Row_m^\ell$, the maps $\alpha|_{\Row_m^\ell}$ and $\operatorname{ret}$ act on different factors, so \lk{section*.1381}{Lemma\nobreakspace 13.3.3\null \nobreakspace\textup{{\textup  {(i)}}\null }} gives, row by row,
\[
  (\alpha\times\id_{\Delta^p})^*E^{\operatorname{ret}}
  =(\id_{M\times\DSt{\ell}}\times\operatorname{ret})^*\bigl((\alpha\times\id_K)^*E_K\bigr).
\]
Suppose that $(\alpha\times\id_K)^*E_K=E'\times K$.
Every $T\in E'$ is connected, because $T\times K$ is, so the preimage $T\times\Delta^p$ of $T\times K$ is connected.
Hence $(\alpha\times\id_{\Delta^p})^*E^{\operatorname{ret}}=E'\times\Delta^p$.
\end{proof}

\begin{lemma}[Gluing row charts across horn facets]
\label{lem:flfam-row-chart-gluing-star-shaped}
Let $n\geq1$, $p\geq1$, $0\leq i\leq p$, let $M^\circ\in\{\mathring D^n,\R^n\}$, let $S_{\mathrm{row}}$ be a nonempty connected PL manifold with boundary, and let $K=\abs{\Lambda_i^p}=\bigcup_{j\neq i}F_j$ (\lk{construction.13.11.3}{Construction\nobreakspace 13.11.3\null }).
Fix $q_0\in K$ with active facet set $J_0=\{j\neq i:q_0\in F_j\}\neq\varnothing$, fix $(x_0,t_0)\in M^\circ\times S_{\mathrm{row}}$, and let $0\leq a\leq n$.
Let $\mathcal E_K$ be a partition of $M^\circ\times S_{\mathrm{row}}\times K$ into connected subsets, with piece $A_0\in\mathcal E_K$ containing $(x_0,t_0,q_0)$, such that for every $j\in J_0$:
\begin{enumerate}[label=\textup{(\arabic*)}]
  \item\ilb{item:flfam-row-chart-gluing-facet-plstrat} $\mathcal E_{F_j}=\mathcal E_K|_{M^\circ\times S_{\mathrm{row}}\times F_j}\in\PLStrat$, and for every piece $A\in\mathcal E_K$ the intersection $A\cap(M^\circ\times S_{\mathrm{row}}\times F_j)$ is a single stratum of $\mathcal E_{F_j}$;
  \item\ilb{item:flfam-row-chart-gluing-facet-charts} $\mathcal E_{F_j}$ admits a row chart at $(x_0,t_0,q_0)$ of spatial dimension $a$ (\lk{definition.13.2.16}{Definition\nobreakspace 13.2.16\null }, with base $S_{\mathrm{row}}\times F_j$).
\end{enumerate}
Write $M^{\circ,(a)}=(-1,1)^a$ if $M^\circ=\mathring D^n$ and $M^{\circ,(a)}=\R^a$ if $M^\circ=\R^n$.
Then there exist a connected relatively open neighbourhood $W\subseteq M^{\circ,(a)}\times S_{\mathrm{row}}$ of $(\last_a x_0,t_0)$, an open neighbourhood $U_K\subseteq K$ of $q_0$, a compact object $L\in\PLStrat$, an open neighbourhood $O\subseteq M^\circ\times S_{\mathrm{row}}\times U_K$ of $(x_0,t_0,q_0)$, and a PL homeomorphism
\[
  \Phi\colon(W\times U_K)\times\Cone(L)\xrightarrow{\;\cong\;}O
\]
such that $(\last_a,\pr_{S_{\mathrm{row}}},\pr_K)\circ\Phi=\pr_{W\times U_K}$, $\Phi((W\times U_K)\times\{0\})=A_0\cap O$, and $\{\Phi((W\times U_K)\times T):T\text{ is a stratum of }\Cone(L)\}=\mathcal E_K|_O$.
\end{lemma}
\begin{proof}[prf:flfam-row-chart-gluing-star-shaped]
Put $z_0=\last_a x_0\in M^{\circ,(a)}$ and list $J_0=\{j_1,\ldots,j_s\}$.
For $\delta>0$, set
\[
  U_K(\delta)=\Bigl\{q\in K:\sum_{\ell\in J_0}q_\ell<\delta,\ \abs{q_\ell-q_{0,\ell}}<\delta\ (\ell\notin J_0\cup\{i\})\Bigr\}.
\]
Choose $\delta_0>0$ with $\delta_0<q_{0,\ell}$ for every $\ell\notin J_0\cup\{i\}$, so that $U_K(\delta_0)\cap F_\ell=\varnothing$ for these $\ell$.
Then for every $\delta\in(0,\delta_0]$, $U_K(\delta)$ is an open neighbourhood of $q_0$ in $K$, its intersection with every $F_j$ ($j\in J_0$) is convex and contains $q_0$, and every sub-horn retraction $\operatorname{ret}_{I_0}$ ($\varnothing\neq I_0\subseteq J_0$, \lk{construction.13.11.3}{Construction\nobreakspace 13.11.3\null }) satisfies $\operatorname{ret}_{I_0}(q_0)=q_0$ and $\operatorname{ret}_{I_0}(U_K(\delta))\subseteq U_K(\delta)$ by \lk{lemma.13.11.4}{Lemma\nobreakspace 13.11.4\null }.

\emph{Step~1: normalizing the facet row charts.}
By~\lk{section*.1577}{\textup{{\textup  {(2)}}\null }}, each $\mathcal E_{F_j}$ ($j\in J_0$) has a row chart $\varphi_j\colon V_j\times\Cone(L_j)\xrightarrow{\cong}\mathcal E_{F_j}|_{O_j}$ at $(x_0,t_0,q_0)$ of spatial dimension $a$ over a connected relatively open $V_j\subseteq M^{\circ,(a)}\times S_{\mathrm{row}}\times F_j$.
Put $L=L_{j_1}\in\PLStrat$ and choose $\varepsilon_0>0$ so small that $\varphi_{j_1,(z_0,t_0,q_0)}(\Cone_{<\varepsilon_0}(L))$ lies inside the image of every $\varphi_{j,(z_0,t_0,q_0)}$ ($j\in J_0$).
Precomposing each $\varphi_j$ with $\id\times(\varphi_{j,(z_0,t_0,q_0)}^{-1}\circ\varphi_{j_1,(z_0,t_0,q_0)}\circ\operatorname{sh}_{\varepsilon_0})$ (\lk{lemma.11.2.24}{Lemma\nobreakspace 11.2.24\null }\lk{section*.1283}{\textup{{\textup  {(i)}}\null }},\lk{section*.1284}{\textup{{\textup  {(ii)}}\null }}) normalizes all $\varphi_j$ to share $L$ and agree over $(z_0,t_0,q_0)$.

\emph{Step~2: inductive gluing across the facets through $q_0$.}
For $1\leq r'\leq s$, put $K^{(r')}=\bigcup_{u=1}^{r'}F_{j_u}$.
We build by induction on $1\leq r'\leq s$ a connected relatively open neighbourhood $W_{r'}\subseteq M^{\circ,(a)}\times S_{\mathrm{row}}$ of $(z_0,t_0)$, numbers $\delta_{r'}\in(0,\delta_0]$ and $\varepsilon_{r'}>0$, and a PL homeomorphism
\[
  \Phi^{(r')}\colon W_{r'}\times\bigl(K^{(r')}\cap U_K(\delta_{r'})\bigr)\times\Cone_{<\varepsilon_{r'}}(L)\xrightarrow{\;\cong\;}O^{(r')}
\]
onto an open subset $O^{(r')}\subseteq M^\circ\times S_{\mathrm{row}}\times(K^{(r')}\cap U_K(\delta_{r'}))$ over $W_{r'}\times(K^{(r')}\cap U_K(\delta_{r'}))$ (in the coordinates $(\last_a,\pr_{S_{\mathrm{row}}},\pr_K)$), agreeing with $\varphi_{j_1}$ over $(z_0,t_0,q_0)$ and mapping the product strata onto $(\mathcal E_K|_{M^\circ\times S_{\mathrm{row}}\times K^{(r')}})|_{O^{(r')}}$.
For $r'=1$, restrict $\varphi_{j_1}$ to a product $W_1\times(F_{j_1}\cap U_K(\delta_1))\times\Cone_{<\varepsilon_1}(L)\subseteq V_{j_1}\times\Cone(L)$.

At step $r'\geq2$, put $K'_{r'}=F_{j_{r'}}\cap K^{(r'-1)}$ and $\operatorname{ret}_{r'}=\operatorname{ret}_{\{j_1,\ldots,j_{r'-1}\}}$.
For $q'\in K'_{r'}$ near $q_0$, define the change of cone coordinate from the glued chart to the new facet chart by
\[
  \tau_{z,t,q'}(\nu)=\pr_{\Cone(L)}\varphi_{j_{r'}}^{-1}\bigl(\Phi^{(r'-1)}(z,t,q',\nu)\bigr).
\]
On the new facet, extend this change of coordinate along $\operatorname{ret}_{r'}$ and set
\[
  \widetilde\varphi_{r'}(z,t,q,\nu)=\varphi_{j_{r'}}\bigl(z,t,q,\tau_{z,t,\operatorname{ret}_{r'}(q)}(\nu)\bigr).
\]
The two charts agree over $(z_0,t_0,q_0)$, $\operatorname{ret}_{r'}(q_0)=q_0$, and a smaller closed truncated cone on compact $L$ is compact.
Hence we may shrink $W_{r'}\subseteq W_{r'-1}$, $\delta_{r'}\leq\delta_{r'-1}$, and $\varepsilon_{r'}\leq\varepsilon_{r'-1}$ so that $\widetilde\varphi_{r'}$ is defined on $W_{r'}\times(F_{j_{r'}}\cap U_K(\delta_{r'}))\times\Cone_{<\varepsilon_{r'}}(L)$ with base connected inside $V_{j_{r'}}$.

On an open neighbourhood of the image, the inverse formula reads the cone coordinate in $\varphi_{j_{r'}}$ at $(z,t,q)$ and applies $\tau_{z,t,\operatorname{ret}_{r'}(q)}^{-1}$ (with $z=\last_a x$).
Both maps are jointly PL (\lk{section*.1241}{Lemma\nobreakspace 11.1.13\null \nobreakspace\textup{{\textup  {(ii)}}\null }}).
Restricting to points whose inverse lies in the displayed domain gives an open image on which the formulas are mutually inverse.
On $K'_{r'}\cap U_K(\delta_{r'})$, we have $\operatorname{ret}_{r'}=\id$, so $\widetilde\varphi_{r'}$ agrees with $\Phi^{(r'-1)}$ there.
For every $(z,t,q,\nu)$ with $q\in F_{j_{r'}}\cap U_K(\delta_{r'})$, the points $(z,t,\operatorname{ret}_{r'}(q))$ and $(z,t,q)$ lie in the connected base $V_{j_{r'}}$ with the same cone coordinate $\tau_{z,t,\operatorname{ret}_{r'}(q)}(\nu)$ in $\varphi_{j_{r'}}$, so $\widetilde\varphi_{r'}(z,t,q,\nu)$ and $\Phi^{(r'-1)}(z,t,\operatorname{ret}_{r'}(q),\nu)$ lie in the same stratum of $\mathcal E_{F_{j_{r'}}}$, hence in the same piece of $\mathcal E_K$.
Let $O^{(r')}$ be the union of the image of $\widetilde\varphi_{r'}$ and the image under $\Phi^{(r'-1)}$ of $W_{r'}\times(K^{(r'-1)}\cap U_K(\delta_{r'}))\times\Cone_{<\varepsilon_{r'}}(L)$.
Both maps preserve $q$ and agree over $K'_{r'}$, so $O^{(r')}$ meets each of the closed subsets $M^\circ\times S_{\mathrm{row}}\times(K^{(r'-1)}\cap U_K(\delta_{r'}))$ and $M^\circ\times S_{\mathrm{row}}\times(F_{j_{r'}}\cap U_K(\delta_{r'}))$ in the image of one map, which is relatively open.
Hence $O^{(r')}$ is open, and the two maps and their inverses paste to a homeomorphism $\Phi^{(r')}$ onto $O^{(r')}$.
It is PL on two closed subpolyhedra that cover its domain (\lk{lemma.11.1.24}{Lemma\nobreakspace 11.1.24\null }), so it is PL by \lk{proposition.A.11.2}{Proposition\nobreakspace A.11.2\null } and a PL homeomorphism by \lk{section*.1247}{Lemma\nobreakspace 11.1.17\null \nobreakspace\textup{{\textup  {(i)}}\null }}.

Because $K^{(r')}\cap U_K(\delta_{r'})$ is star-shaped at $q_0$ (its intersection with each facet $F_{j_u}$ is convex and contains $q_0$), the base $W_{r'}\times(K^{(r')}\cap U_K(\delta_{r'}))$ is connected.
By~\lk{section*.1576}{\textup{{\textup  {(1)}}\null }}, for every piece $A\in\mathcal E_K$, all strata of $\Cone_{<\varepsilon_{r'}}(L)\in\PLStrat$ (\lk{lemma.11.2.38}{Lemma\nobreakspace 11.2.38\null }) mapping into $A$ map on $F_{j_1}$ into the single pure-dimensional stratum $A\cap(M^\circ\times S_{\mathrm{row}}\times F_{j_1})$ of $\mathcal E_{F_{j_1}}$, hence share one dimension and are pairwise separated (\lk{section*.1297}{Proposition\nobreakspace 11.2.31\null \nobreakspace\textup{{\textup  {(ii)}}\null }}).
Therefore the images under $\Phi^{(r')}$ of the product sets $W_{r'}\times(K^{(r')}\cap U_K(\delta_{r'}))\times T$ ($T$ a stratum of $\Cone_{<\varepsilon_{r'}}(L)$) are the connected components of the intersections of pieces of $\mathcal E_K$ with $O^{(r')}$, which completes the induction.

\emph{Step~3: re-expansion.}
At $r'=s$, we have $K^{(s)}\cap U_K(\delta_s)=U_K(\delta_s)$.
Set $W=W_s$, $U_K=U_K(\delta_s)$, $O=O^{(s)}$, and re-expand $\Cone_{<\varepsilon_s}(L)\simeq_{\PL}\Cone(L)$ by $\operatorname{sh}_{\varepsilon_s}$ (\lk{lemma.11.2.24}{Lemma\nobreakspace 11.2.24\null }\lk{section*.1283}{\textup{{\textup  {(i)}}\null }},\lk{section*.1284}{\textup{{\textup  {(ii)}}\null }}) to obtain $\Phi\colon(W\times U_K)\times\Cone(L)\xrightarrow{\cong}O$.
Since every stratum $T\neq\{0\}$ of $\Cone(L)$ maps on $F_{j_1}$ into a stratum of strictly larger dimension than $A_0\cap(M^\circ\times S_{\mathrm{row}}\times F_{j_1})$, we have $\Phi((W\times U_K)\times\{0\})=A_0\cap O$.
\end{proof}

\begin{lemma}[Horn-retraction extensions are flagged-stratified]
\label{lem:flfam-horn-row-charts}
Assume \lk{hypothesis.13.11.5}{Hypothesis\nobreakspace 13.11.5\null }, and let $E^{\operatorname{ret}}=(\id_{M\times\DSt{k}}\times\operatorname{ret})^*E_K$ be the horn-retraction extension of \lk{lemma.13.11.6}{Lemma\nobreakspace 13.11.6\null }.
Then $(E^{\operatorname{ret}})|_{M^\circ\times\DSt{k}\times\Delta^p}$ is flagged-stratified (\lk{definition.13.2.25}{Definition\nobreakspace 13.2.25\null }) with dimension threshold $r$ (\lk{definition.13.2.13}{Definition\nobreakspace 13.2.13\null }).
\end{lemma}
\begin{proof}[prf:flfam-horn-row-charts]
By \lk{section*.1573}{Lemma\nobreakspace 13.11.6\null \nobreakspace\textup{{\textup  {(i)}}\null }} and \lk{lemma.11.2.36}{Lemma\nobreakspace 11.2.36\null }, $(E^{\operatorname{ret}})|_{M^\circ\times\DSt{k}\times\Delta^p}\in\PLStrat$ refines the rows of $\DSt{k}\times\Delta^p$.
Fix $0\leq m\leq k$ and put $Y=M^\circ\times\Row_m^k$ and $\mathcal E_K=E_K|_{Y\times K}$.
For every $j\neq i$, the restriction $E_{F_j}|_{Y\times F_j}$ belongs to $\PLStrat$ and admits a row chart at every point (\lk{section*.1571}{Hypothesis\nobreakspace 13.11.5\null \nobreakspace\textup{{\textup  {(2)}}\null }}, \lk{corollary.13.4.44}{Corollary\nobreakspace 13.4.44\null }, \lk{lemma.11.2.42}{Lemma\nobreakspace 11.2.42\null }).
Every $G_j$ preserves the rows, and the signed cubical faces when $M=D^n$, and every $S_K$ is a union of connected sets $G_j(S_*\times F_j)$ that contain $S_*\times\{e_i\}$.
Hence the pieces of $\mathcal E_K$ are the sets $S_K$ with $S_*\subseteq Y$, and by \lk{section*.1573}{Lemma\nobreakspace 13.11.6\null \nobreakspace\textup{{\textup  {(i)}}\null }} the intersection $S_K\cap(Y\times F_j)=G_j(S_*\times F_j)$ is a single stratum of $E_{F_j}|_{Y\times F_j}$ for every $j\neq i$.

Fix a point $(x_0,t_0,q_1)\in Y\times\Delta^p$, and set $q_0=\operatorname{ret}(q_1)\in K$ and $J_0=\{j\neq i:q_0\in F_j\}\neq\varnothing$.
Let $A_K$ be the piece of $\mathcal E_K$ through $(x_0,t_0,q_0)$, with $A_*\in E_*$ the corresponding stratum.
By \lk{lemma.11.5.3}{Lemma\nobreakspace 11.5.3\null } and \lk{lemma.13.2.17}{Lemma\nobreakspace 13.2.17\null }, for every $j\in J_0$ the row charts of $E_{F_j}|_{Y\times F_j}$ at $(x_0,t_0,q_0)$ have spatial dimension
\[
  a=\dim G_j(A_*\times F_j)-\dim(\Row_m^k\times F_j)=\dim A_*-m,
\]
which does not depend on $j$ and is at least $r$ by \lk{section*.1571}{Hypothesis\nobreakspace 13.11.5\null \nobreakspace\textup{{\textup  {(2)}}\null }}.
Applying \lk{lemma.13.11.7}{Lemma\nobreakspace 13.11.7\null } with $S_{\mathrm{row}}=\Row_m^k$ yields a chart $\Phi\colon(W\times U_K)\times\Cone(L)\xrightarrow{\cong}O$ of $\mathcal E_K$ over $W\times U_K$ with $\Phi((W\times U_K)\times\{0\})=A_K\cap O$.
Choose a connected open neighbourhood $V_1\subseteq\operatorname{ret}^{-1}(U_K)$ of $q_1$ in $\Delta^p$.
By \lk{lemma.11.2.45}{Lemma\nobreakspace 11.2.45\null } applied along $\id_W\times\operatorname{ret}|_{V_1}\colon W\times V_1\to W\times U_K$, the map
\[
  \Phi^{\operatorname{ret}}\colon(W\times V_1)\times\Cone(L)\xrightarrow{\;\cong\;}O^{\operatorname{ret}},
  \qquad
  \Phi^{\operatorname{ret}}(z,t,q,\nu)=\bigl(\pr_{M^\circ}\Phi(z,t,\operatorname{ret}(q),\nu),\,t,\,q\bigr),
\]
is a cone chart of $E^{\operatorname{ret}}|_{Y\times\Delta^p}$ (\lk{section*.1381}{Lemma\nobreakspace 13.3.3\null \nobreakspace\textup{{\textup  {(i)}}\null }}).
Its vertex section is $O^{\operatorname{ret}}\cap(\id_Y\times\operatorname{ret})^{-1}(A_K)$.
This set is connected and contains $(x_0,t_0,q_1)$, so it is the intersection of $O^{\operatorname{ret}}$ with the piece of $E^{\operatorname{ret}}$ through that point.
Thus $\Phi^{\operatorname{ret}}$ is a row chart at $(x_0,t_0,q_1)$ of spatial dimension $a\geq r$.
Hence $(E^{\operatorname{ret}})|_{M^\circ\times\DSt{k}\times\Delta^p}$ is flagged-stratified with dimension threshold $r$ (\lk{corollary.13.4.44}{Corollary\nobreakspace 13.4.44\null }, \lk{lemma.13.2.17}{Lemma\nobreakspace 13.2.17\null }).
\end{proof}

\begin{lemma}[Partitions into connected sets are determined on finite closed covers]
\label{lem:flfam-closed-cover-partitions}
Let $Y$ be a topological space with a finite closed cover $Y=Y_1\cup\cdots\cup Y_m$, and let $\mathcal A$ and $\mathcal A'$ be partitions of $Y$ into nonempty connected sets.
If, for every $1\leq j\leq m$, the component restrictions $\mathcal A|_{Y_j}$ and $\mathcal A'|_{Y_j}$ (\lk{definition.13.2.9}{Definition\nobreakspace 13.2.9\null }) are equal and finite, then $\mathcal A=\mathcal A'$.
\end{lemma}
\begin{proof}[prf:flfam-closed-cover-partitions]
Let $A\in\mathcal A$ and $A'\in\mathcal A'$ with $A\cap A'\neq\varnothing$.
For every $j$, the set $A\cap Y_j$ has finitely many connected components.
Each of them is closed in $A\cap Y_j$, hence in $A$, and is a piece of $\mathcal A'|_{Y_j}$, hence lies in a single member of $\mathcal A'$.
Both $A\cap A'$ and $A\setminus A'$ are therefore finite unions of closed subsets of $A$.
Because $A$ is connected, $A\subseteq A'$, and $A'\subseteq A$ by symmetry.
\end{proof}

\begin{lemma}[External horn fillers for normal families]
\label{lem:flfam-normal-external-horns}
Let $n,k\geq0$, $0\leq r\leq n$, $p\geq1$, and $0\leq i\leq p$, and let $\operatorname{ret}\colon\Delta^p\to\abs{\Lambda_i^p}$ be the horn retraction of \lk{construction.13.11.3}{Construction\nobreakspace 13.11.3\null }.
\begin{enumerate}[label=\textup{(\roman*)}]
  \item\ilb{item:flfam-normal-external-horns-filler} For every horn $E_K\colon\Lambda_i^p\to\Norm_{n,k}^{\geq r}$ (viewed as the partition of $D^n\times\DSt{k}\times\abs{\Lambda_i^p}$ into connected sets that restricts to its facet families), the component pullback $E^{\operatorname{ret}}=(\id_{D^n\times\DSt{k}}\times\operatorname{ret})^*E_K$ belongs to $\Norm_{n,k,p}^{\geq r}$ and extends $E_K$.
  It satisfies $(E^{\operatorname{ret}})_J^\epsilon=(\id\times\operatorname{ret})^*((E_K)_J^\epsilon)$ for every $(J,\epsilon)\in\mathcal F_n$, and
  \[
    (\abs{\delta}\times\id_{\Delta^p})^*E^{\operatorname{ret}}
    =(\id_{D^n\times\DSt{\ell}}\times\operatorname{ret})^*\bigl((\abs{\delta}\times\id_{\abs{\Lambda_i^p}})^*E_K\bigr)
  \]
  for every injective monotone map $\delta\colon[\ell]\to[k]$ (in particular, the directed suffix inclusion of \lk{definition.13.11.2}{Definition\nobreakspace 13.11.2\null }).
  \item\ilb{item:flfam-normal-external-horns-constant} In~\lk{section*.1581}{\textup{{\textup  {(i)}}\null }}, if $E_K$ is constant along $\abs{\delta}$ with value $E'$ (\lk{definition.13.11.1}{Definition\nobreakspace 13.11.1\null }), then $E^{\operatorname{ret}}$ is constant along $\abs{\delta}$ with value $E'$.
  \item\ilb{item:flfam-normal-external-horns-profiles} For every horn $B_K\colon\Lambda_i^p\to\ProfOp_{n,k}^{\geq r}$ (\lk{definition.13.8.14}{Definition\nobreakspace 13.8.14\null }), facewise pullback along $\operatorname{ret}$ defines a $p$-simplex $B^{\operatorname{ret}}\in\ProfOp_{n,k,p}^{\geq r}$ extending $B_K$.
\end{enumerate}
\end{lemma}
\begin{proof}[prf:flfam-normal-external-horns]
Put $K=\abs{\Lambda_i^p}=\bigcup_{j\neq i}F_j$ (\lk{construction.13.11.3}{Construction\nobreakspace 13.11.3\null }), and let $E_{F_j}\in\Norm_{n,k}^{\geq r}(F_j)$ ($j\neq i$) be the facet families of $E_K$, which agree over the intersections of the facets.
Each $E_{F_j}$ is finite, because its strata form a locally finite family in a compact space (\lk{section*.1297}{Proposition\nobreakspace 11.2.31\null \nobreakspace\textup{{\textup  {(ii)}}\null }}).
By \lk{lemma.13.11.9}{Lemma\nobreakspace 13.11.9\null }, $E_K$ is the only partition of $D^n\times\DSt{k}\times K$ into connected sets that restricts to $E_{F_j}$ for every $j\neq i$.

For $n=0$, the pieces of $E_K$ and $E^{\operatorname{ret}}$ are the rows of $\DSt{k}$ times $K$ and $\Delta^p$, respectively, base change along $\abs{\delta}$ takes rows to rows, and $\ProfOp_{0,k}^{\geq0}$ is $\Delta^0$, so all three assertions hold; assume $n\geq1$.

\emph{The extension $E^{\operatorname{ret}}$.}
Each $E_{F_j}$ admits a normalized face-preserving external splitting $G_j\colon E_*\times F_j\xrightarrow{\cong}E_{F_j}$ over $\DSt{k}\times F_j$ at $e_i$ by \lk{section*.1556}{Proposition\nobreakspace 13.10.1\null \nobreakspace\textup{{\textup  {(i)}}\null }}.
Hence the facet families satisfy \lk{hypothesis.13.11.5}{Hypothesis\nobreakspace 13.11.5\null } with $(M,M^\circ)=(D^n,\mathring D^n)$ (\lk{definition.13.8.7}{Definition\nobreakspace 13.8.7\null }).
The sets $S_K$ of that hypothesis are connected, because the sets $G_j(S_*\times F_j)$ all contain $S_*\times\{e_i\}$, and they restrict to every $E_{F_j}$ by \lk{section*.1573}{Lemma\nobreakspace 13.11.6\null \nobreakspace\textup{{\textup  {(i)}}\null }}, so they are the pieces of $E_K$.
By \lk{lemma.13.11.6}{Lemma\nobreakspace 13.11.6\null } and \lk{lemma.13.11.8}{Lemma\nobreakspace 13.11.8\null }, $E^{\operatorname{ret}}\in\PLStrat$ refines the cubical faces and rows, extends $E_K$, has flagged-stratified interior $(E^{\operatorname{ret}})^\circ$ of threshold $r$, and commutes with base change along $\abs{\delta}$.
Assertion~\lk{section*.1582}{\textup{{\textup  {(ii)}}\null }} is the last part of \lk{section*.1574}{Lemma\nobreakspace 13.11.6\null \nobreakspace\textup{{\textup  {(ii)}}\null }}.

\emph{Collars.}
For $(J,\epsilon)\in\mathcal F_n$ put $(E_K)_J^\epsilon=(\zeta_J^\epsilon\times\id)^*E_K$.
By \lk{section*.1381}{Lemma\nobreakspace 13.3.3\null \nobreakspace\textup{{\textup  {(i)}}\null }}, this partition restricts to $(E_{F_j})_J^\epsilon$ over every $F_j$, and $(E^{\operatorname{ret}})_J^\epsilon=(\id\times\operatorname{ret})^*((E_K)_J^\epsilon)$.
Let $d_j\in(0,1)$ be a collar width of $E_{F_j}$, put $\delta_0=\min_{j\neq i}d_j$, and fix $1\leq m\leq n$ and $\epsilon\in\{-,+\}$.
With $\kappa_{\{m\}}^\epsilon$ of width $\delta_0$, both
\[
  (\kappa_{\{m\}}^\epsilon\times\id)^*E_K
  \qquad\text{and}\qquad
  (E_K)_{\{m\}}^\epsilon\times[0,\delta_0)_{\mathrm{st}}
\]
are partitions into connected sets that restrict to $(E_{F_j})_{\{m\}}^\epsilon\times[0,\delta_0)_{\mathrm{st}}$ over every $F_j$ (\lk{lemma.13.8.8}{Lemma\nobreakspace 13.8.8\null }, \lk{lemma.13.3.3}{Lemma\nobreakspace 13.3.3\null }\lk{section*.1381}{\textup{{\textup  {(i)}}\null }},\lk{section*.1382}{\textup{{\textup  {(ii)}}\null }}).
These restrictions are finite, because $(E_{F_j})_{\{m\}}^\epsilon$ is a normal family (\lk{proposition.13.8.13}{Proposition\nobreakspace 13.8.13\null }).
By \lk{lemma.13.11.9}{Lemma\nobreakspace 13.11.9\null } the two partitions are equal, and pulling them back along $\operatorname{ret}$ gives
\[
  (\kappa_{\{m\}}^\epsilon\times\id)^*E^{\operatorname{ret}}
  =(E^{\operatorname{ret}})_{\{m\}}^\epsilon\times[0,\delta_0)_{\mathrm{st}}.
\]
Hence $E^{\operatorname{ret}}\in\Norm_{n,k,p}^{\geq r}$ (\lk{definition.13.8.7}{Definition\nobreakspace 13.8.7\null }), which proves~\lk{section*.1581}{\textup{{\textup  {(i)}}\null }}.

\emph{Profiles.}
For~\lk{section*.1583}{\textup{{\textup  {(iii)}}\null }}, a horn $B_K\colon\Lambda_i^p\to\ProfOp_{n,k}^{\geq r}$ is a compatible family of horns $(B_K)_J^\epsilon\colon\Lambda_i^p\to\Norm_{n-\abs{J},k}^{\geq r_J}$ indexed by $(J,\epsilon)\in\mathcal F_n$ (\lk{definition.13.8.14}{Definition\nobreakspace 13.8.14\null }).
Pulling each back along $\operatorname{ret}$ gives $p$-simplices by~\lk{section*.1581}{\textup{{\textup  {(i)}}\null }}.
For a nonidentity transition of $\mathcal F_n$, the collar profile of the source partition over $K$ has connected pieces and restricts over every $F_j$ to the facet family of the target horn, so it is the target partition by the uniqueness above.
The profile formula in~\lk{section*.1581}{\textup{{\textup  {(i)}}\null }} then takes the filler of the source to the filler of the target.
Hence the fillers define $B^{\operatorname{ret}}\in\ProfOp_{n,k,p}^{\geq r}$ extending $B_K$.
\end{proof}

\begin{lemma}[Corner pullbacks of a normal boundary profile agree on overlaps]
\label{lem:flfam-corner-pullbacks-agree}
Let $n\geq1$, $k\geq0$, $0\leq r\leq n$, let $P'$ be a parameter polytope, put $C'=\DSt{k}\times P'$, and let $B=(B_J^\epsilon)_{(J,\epsilon)\in\mathcal F_n}\in\ProfOp_{n,k}^{\geq r}(P')$ have common collar width $\eta\in(0,1)$ (\lk{definition.13.8.14}{Definition\nobreakspace 13.8.14\null }).
Let $X\subseteq\R^n$ and $C$ be topological spaces, and let $\psi\colon X\times C\to C'$ be continuous.
For every $(J,\epsilon)\in\mathcal F_n$, set
\[
  V_J^\epsilon=\bigl\{x\in X:\epsilon_j x_j\in(1-\eta,1+\eta)\ (j\in J),\ \abs{x_\ell}<1\ (\ell\notin J)\bigr\},
\]
define $\pi_J^\epsilon\colon V_J^\epsilon\times C\to\mathring D^{n-\abs{J}}\times C'$ by $\pi_J^\epsilon(x,c)=(p_J x,\psi(x,c))$ (interpreting $\mathring D^0=\{0\}$ and $(B_J^\epsilon)^\circ=C'$ with its row stratification when $\abs{J}=n$), and put $\mathcal P_J^\epsilon=(\pi_J^\epsilon)^*(B_J^\epsilon)^\circ$ (\lk{definition.13.2.9}{Definition\nobreakspace 13.2.9\null }).
Then for all $(J,\epsilon),(J',\epsilon')\in\mathcal F_n$, the partitions $\mathcal P_J^\epsilon$ and $\mathcal P_{J'}^{\epsilon'}$ coincide on $(V_J^\epsilon\cap V_{J'}^{\epsilon'})\times C$.
\end{lemma}
\begin{proof}[prf:flfam-corner-pullbacks-agree]
If $x\in V_J^\epsilon\cap V_{J'}^{\epsilon'}$, then for every $j\in J\cap J'$ we have $\epsilon_j x_j>1-\eta>0$ and $\epsilon'_j x_j>1-\eta>0$, so $\epsilon_j=\epsilon'_j$; putting $J''=J\cup J'$ and $\epsilon''=\epsilon\cup\epsilon'$, we have $x\in V_{J''}^{\epsilon''}$.
It therefore suffices to verify that $\mathcal P_J^\epsilon$ and $\mathcal P_{J''}^{\epsilon''}$ coincide on $O=(V_J^\epsilon\cap V_{J''}^{\epsilon''})\times C$ whenever $J\subsetneq J''$ and $\epsilon''|_J=\epsilon$.

Fix such $J\subsetneq J''$ (forcing $\abs{J}<n$), and set $(K',\eta')=((J''\setminus J)^{\setminus J},(\epsilon''|_{J''\setminus J})^{\setminus J})$ (\lk{section*.1505}{Notation\nobreakspace 13.6.1\null \nobreakspace\textup{{\textup  {(3)}}\null }}).
For every $x\in V_J^\epsilon\cap V_{J''}^{\epsilon''}$ and every $i\in J''\setminus J$, we have $\abs{x_i}<1$ and $\epsilon''_i x_i>1-\eta$, so $w_i(x)=1-\epsilon''_i x_i\in(0,\eta)$.
Thus $\pi_J^\epsilon|_O=(\kappa_{K'}^{\eta'}\times\id_{C'})\circ\sigma$, where $\sigma\colon O\to\mathring D^{n-\abs{J''}}\times(0,\eta)^{K'}\times C'$ sends $(x,c)\mapsto(p_{J''}x,(w_i(x))_{i\in J''\setminus J},\psi(x,c))$, and $\pr_{\mathring D^{n-\abs{J''}}\times C'}\circ\sigma=\pi_{J''}^{\epsilon''}|_O$.
By compatibility of $B$ (\lk{definition.13.8.14}{Definition\nobreakspace 13.8.14\null }) and simultaneous collars of width $\eta$ (\lk{lemma.13.8.8}{Lemma\nobreakspace 13.8.8\null }), we have
\[
  (\kappa_{K'}^{\eta'}\times\id_{C'})^*(B_J^\epsilon)^\circ
  =(B_{J''}^{\epsilon''})^\circ\times(0,\eta)^{K'}
  =\pr_{\mathring D^{n-\abs{J''}}\times C'}^*(B_{J''}^{\epsilon''})^\circ,
\]
where the second equality uses \lk{section*.1382}{Lemma\nobreakspace 13.3.3\null \nobreakspace\textup{{\textup  {(ii)}}\null }} because $(0,\eta)^{K'}$ is connected.
Pulling back along $\sigma$ via \lk{section*.1381}{Lemma\nobreakspace 13.3.3\null \nobreakspace\textup{{\textup  {(i)}}\null }} gives $\mathcal P_J^\epsilon|_O=\mathcal P_{J''}^{\epsilon''}|_O$.
\end{proof}

\begin{construction}[Tapered collars]
\label{con:flfam-tapered-collar}
Let $n\geq1$, $k\geq0$, $0\leq r\leq n$, and let $P$ be a parameter polytope.
Let $B\in\ProfOp_{n,k}^{\geq r}(P\times[0,1])$ have common collar width $\eta\in(0,1)$ (\lk{definition.13.8.14}{Definition\nobreakspace 13.8.14\null }), let $I\subseteq(1-\eta,1+\eta)$ be an open interval, and let $\lambda\colon I\times[0,1]\to[0,1]$ be PL.
For every $(J,\epsilon)\in\mathcal F_n$, using the corner neighbourhood $U_J^\epsilon(I,\eta)$ of \lk{notation.13.8.1}{Notation\nobreakspace 13.8.1\null }, let $\mathcal P_J^\epsilon$ be the component pullback of $(B_J^\epsilon)^\circ$ to $U_J^\epsilon(I,\eta)\times\DSt{k}\times P\times[0,1]$ along the PL map $(x,t,p,s)\mapsto(p_J x,t,p,\lambda(\norm{x}_\infty,s))$ (\lk{definition.13.2.9}{Definition\nobreakspace 13.2.9\null }).
The \emph{tapered collar} $\mathcal T(B,\lambda)$ is the partition of $\{x\in\R^n:\norm{x}_\infty\in I\}\times\DSt{k}\times P\times[0,1]$ into the equivalence classes of the equivalence relation generated by lying in a common piece of some $\mathcal P_J^\epsilon$ ($(J,\epsilon)\in\mathcal F_n$).
\end{construction}

\needspace{6\baselineskip}
\begin{lemma}[Regularity of tapered normal collars]
\label{lem:flfam-tapered-collar}
In \lk{construction.13.11.12}{Construction\nobreakspace 13.11.12\null }, put $C_I=\DSt{k}\times P\times[0,1]$.
Then:
\begin{enumerate}[label=\textup{(\roman*)}]
  \item\ilb{item:flfam-tapered-collar-gluing} every local pullback $\mathcal P_J^\epsilon$ belongs to $\PLStrat$, they agree on overlaps, and the tapered collar $\mathcal T(B,\lambda)$ belongs to $\PLStrat$ and satisfies $\mathcal T(B,\lambda)|_{U_J^\epsilon(I,\eta)\times C_I}=\mathcal P_J^\epsilon$ for every $(J,\epsilon)\in\mathcal F_n$;
  \item\ilb{item:flfam-tapered-collar-row-charts} $\mathcal T(B,\lambda)$ has a row chart of spatial dimension at least $r$ at every point (\lk{definition.13.2.16}{Definition\nobreakspace 13.2.16\null }, with base rows $\Row_m^k\times P\times[0,1]$).
\end{enumerate}
\end{lemma}
\begin{proof}[prf:flfam-tapered-collar]
Write $S_I=\{x\in\R^n:\norm{x}_\infty\in I\}$ and $\pi_J^\epsilon\colon U_J^\epsilon(I,\eta)\times C_I\to\mathring D^{n-\abs{J}}\times C_I$, $(x,t,p,s)\mapsto(p_J x,t,p,\lambda(\norm{x}_\infty,s))$.

\emph{Step~1: overlap agreement of the local pullbacks $\mathcal P_J^\epsilon$.}
Applying \lk{lemma.13.11.11}{Lemma\nobreakspace 13.11.11\null } with $X=S_I$, $C=C'=C_I$, and $\psi(x,t,p,s)=(t,p,\lambda(\norm{x}_\infty,s))$ (noting $V_J^\epsilon=U_J^\epsilon(I,\eta)$) shows that $\mathcal P_J^\epsilon$ and $\mathcal P_{J'}^{\epsilon'}$ coincide on $(U_J^\epsilon(I,\eta)\cap U_{J'}^{\epsilon'}(I,\eta))\times C_I$ for all $(J,\epsilon),(J',\epsilon')\in\mathcal F_n$.

\emph{Step~2: every $\mathcal P_J^\epsilon$ belongs to $\PLStrat$ and admits row charts of spatial dimension at least $r$.}
Fix $(J,\epsilon)\in\mathcal F_n$.
Choose locally finite triangulations of $U_J^\epsilon(I,\eta)\times C_I$ (\lk{lemma.11.1.15}{Lemma\nobreakspace 11.1.15\null }) and $B_J^\epsilon$ on whose simplices $\pi_J^\epsilon$ is affine (\lk{definition.11.1.7}{Definition\nobreakspace 11.1.7\null }), and take a common refinement of the target triangulation with a compatible finite triangulation of $B_J^\epsilon\in\PLStrat$ (\lk{corollary.11.2.32}{Corollary\nobreakspace 11.2.32\null }, \lk{section*.1240}{Lemma\nobreakspace 11.1.13\null \nobreakspace\textup{{\textup  {(i)}}\null }}).
Cutting each closed simplex of $U_J^\epsilon(I,\eta)\times C_I$ by the affine preimages of the finitely many closed simplices of $B_J^\epsilon$ met by its image and subdividing without new vertices under a global total vertex order (\lk{proposition.A.11.5}{Proposition\nobreakspace A.11.5\null }, \lk{proposition.A.11.13}{Proposition\nobreakspace A.11.13\null }) yields a compatible locally finite triangulation of $U_J^\epsilon(I,\eta)\times C_I$ whose open simplices each map into one stratum of $(B_J^\epsilon)^\circ$.

Fix $e'_0=(x_0,t_0,p_0,s_0)\in U_J^\epsilon(I,\eta)\times C_I$, set $J_*=\{i:\abs{x_{0,i}}=\norm{x_0}_\infty\}\neq\varnothing$ and $J_{\mathrm{col}}=\{i:\abs{x_{0,i}}>1-\eta\}\supseteq J_*\cup J$, and put $\epsilon_{\mathrm{col},i}=\operatorname{sgn}(x_{0,i})$ for $i\in J_{\mathrm{col}}$.
Choose an open neighbourhood $O_0\subseteq U_J^\epsilon(I,\eta)\cap U_{J_{\mathrm{col}}}^{\epsilon_{\mathrm{col}}}(I,\eta)$ of $x_0$ on which $\norm{x}_\infty=\max_{i\in J_*}\abs{x_i}$.
By Step~1, $\mathcal P_J^\epsilon|_{O_0\times C_I}=(\pi_{J_{\mathrm{col}}}^{\epsilon_{\mathrm{col}}}|_{O_0\times C_I})^*(B_{J_{\mathrm{col}}}^{\epsilon_{\mathrm{col}}})^\circ$.
The partition $(B_{J_{\mathrm{col}}}^{\epsilon_{\mathrm{col}}})^\circ$ on $\mathring D^{n-\abs{J_{\mathrm{col}}}}\times C_I$ is a coordinate-flag row germ of dimension threshold $r_{J_{\mathrm{col}}}$ (\lk{definition.13.8.14}{Definition\nobreakspace 13.8.14\null }, \lk{definition.13.4.5}{Definition\nobreakspace 13.4.5\null }): this follows from \lk{section*.1466}{Lemma\nobreakspace 13.4.45\null \nobreakspace\textup{{\textup  {(i)}}\null }} and \lk{definition.13.8.7}{Definition\nobreakspace 13.8.7\null } when $\abs{J_{\mathrm{col}}}<n$ and by \lk{definition.13.4.5}{Definition\nobreakspace 13.4.5\null } when $\abs{J_{\mathrm{col}}}=n$.
Fix $e'_1\in O_0\times C_I$, let $a\in[r_{J_{\mathrm{col}}},n-\abs{J_{\mathrm{col}}}]$ be the relative spatial dimension of $(B_{J_{\mathrm{col}}}^{\epsilon_{\mathrm{col}}})^\circ$ at $\pi_{J_{\mathrm{col}}}^{\epsilon_{\mathrm{col}}}(e'_1)$, and put $a'=a+\abs{J_{\mathrm{col}}}$.
By \lk{section*.1510}{Lemma\nobreakspace 13.6.6\null \nobreakspace\textup{{\textup  {(iii)}}\null }}, we have $a'\geq\max\{r,n-\min J_{\mathrm{col}}+1\}$ and $J_*\subseteq J_{\mathrm{col}}\subseteq\{n-a'+1,\ldots,n\}$, with $\{n-a'+1,\ldots,n\}$ formed by $J_{\mathrm{col}}$ and the last $a$ indices outside $J_{\mathrm{col}}$.
The projection $p_{J_{\mathrm{col}}}$ preserves the leading $n-a'$ spatial coordinates, and the map preserves the directed coordinate. The other spatial and parameter outputs depend only on $(\last_{a'}x,p,s)$, since the maximum defining $\norm{x}_\infty$ on $O_0$ uses only $J_*$. Thus \lk{section*.1479}{Lemma\nobreakspace 13.5.6\null \nobreakspace\textup{{\textup  {(i)}}\null }} shows that $\pi_{J_{\mathrm{col}}}^{\epsilon_{\mathrm{col}}}|_{O_0\times C_I}$ is trailing for $(B_{J_{\mathrm{col}}}^{\epsilon_{\mathrm{col}}})^\circ$ at $e'_1$.
By \lk{section*.1488}{Lemma\nobreakspace 13.5.9\null \nobreakspace\textup{{\textup  {(i)}}\null }}, $\mathcal P_J^\epsilon|_{O_0\times C_I}$ is a coordinate-flag row germ on $O_0\times C_I$ whose strata have relative spatial dimensions shifted by $\abs{J_{\mathrm{col}}}$, hence at least $r_{J_{\mathrm{col}}}+\abs{J_{\mathrm{col}}}\geq r$.
In particular, $\mathcal P_J^\epsilon$ admits a basic conical chart and a row chart of spatial dimension at least $r$ at $e'_0$.
Since $e'_0\in U_J^\epsilon(I,\eta)\times C_I$ was arbitrary, \lk{lemma.11.3.11}{Lemma\nobreakspace 11.3.11\null } gives $\mathcal P_J^\epsilon\in\PLStrat$.

\emph{Step~3: open-cover gluing gives~\lk{section*.1586}{\textup{{\textup  {(i)}}\null }} and~\lk{section*.1587}{\textup{{\textup  {(ii)}}\null }}.}
Define the PL function $\theta(x)=\min\{\norm{x}_\infty,1-\eta/2\}$ on $S_I$, and for every $(J,\epsilon)\in\mathcal F_n$ define the closed subpolyhedron of $S_I$ (\lk{lemma.11.1.24}{Lemma\nobreakspace 11.1.24\null })
\[
  K_J^\epsilon=\bigl\{x\in S_I:\epsilon_j x_j\geq\theta(x)\ (j\in J),\ \abs{x_\ell}\leq\theta(x)\ (\ell\notin J)\bigr\}.
\]
Since $\norm{x}_\infty\in I\subseteq(1-\eta,1+\eta)$ on $S_I$, we have $1-\eta<\theta(x)\leq1-\eta/2<1$ everywhere on $S_I$, so $K_J^\epsilon\subseteq U_J^\epsilon(I,\eta)$.
Every $x\in S_I$ lies in $K_J^\epsilon$ for the nonempty set $J=\{i:\abs{x_i}\geq\theta(x)\}$ with $\epsilon_j=\operatorname{sgn}(x_j)$ ($j\in J$), so the closed subpolyhedra $K_J^\epsilon\times C_I\subseteq U_J^\epsilon(I,\eta)\times C_I$ cover $S_I\times C_I$ (\lk{definition.11.1.22}{Definition\nobreakspace 11.1.22\null }, \lk{lemma.11.1.24}{Lemma\nobreakspace 11.1.24\null }).
By Steps~1--2 and \lk{lemma.13.3.6}{Lemma\nobreakspace 13.3.6\null }, $\mathcal T(B,\lambda)$ belongs to $\PLStrat$ and satisfies $\mathcal T(B,\lambda)|_{U_J^\epsilon(I,\eta)\times C_I}=\mathcal P_J^\epsilon$ for every $(J,\epsilon)\in\mathcal F_n$, proving~\lk{section*.1586}{\textup{{\textup  {(i)}}\null }}.
Since $\{U_J^\epsilon(I,\eta)\times C_I\}_{(J,\epsilon)\in\mathcal F_n}$ covers $S_I\times C_I$, Step~2 supplies a row chart of $\mathcal T(B,\lambda)$ of spatial dimension at least $r$ at every point, proving~\lk{section*.1587}{\textup{{\textup  {(ii)}}\null }}.
\end{proof}

\begin{definition}[Normal families on $2D^n$ and two-sided collars]
\label{def:flfam-two-sided-collar}
Let $n\geq1$, $k\geq0$, let $P$ be a parameter polytope, and put $C=\DSt{k}\times P$ and $2D^n=[-2,2]^n$.
A \emph{normal family on $2D^n$} (written $E\in\Norm_{n,k}(P)$ on $2D^n$) is a partition of $2D^n\times C$ of the form $\{d(S):S\in G\}$, where $G\in\Norm_{n,k}(P)$ (\lk{definition.13.8.7}{Definition\nobreakspace 13.8.7\null }) and $d(x,c)=(2x,c)$.

Let $E$ be a partition of $2D^n\times C$.
The \emph{face refinement} of $E$ on $D^n$ is the partition of $D^n\times C$ into the pieces of the restrictions $E|_{\sigma\times C}$ (\lk{definition.13.2.9}{Definition\nobreakspace 13.2.9\null }) over all open faces $\sigma$ of $D^n$, including $\mathring D^n$ (\lk{notation.13.8.1}{Notation\nobreakspace 13.8.1\null }).
Let $\eta\in(0,1/4)$ and put $I_\eta=(1-\eta,1+\eta)$.
The partition $E$ has a \emph{two-sided normal collar of width $\eta$ around $\partial D^n$} if its face refinement $F$ on $D^n$ belongs to $\Norm_{n,k}(P)$ and, for every $(J,\epsilon)\in\mathcal F_n$,
\[
  E|_{U_J^\epsilon(I_\eta,\eta)\times C}=(F_J^\epsilon)^\circ\times(-\eta,\eta)^J
\]
in the coordinates $y=p_Jx\in\mathring D^{n-\abs{J}}$ and $w_j=1-\epsilon_jx_j\in(-\eta,\eta)$ ($j\in J$) on $U_J^\epsilon(I_\eta,\eta)$ (\lk{definition.13.8.6}{Definition\nobreakspace 13.8.6\null }, \lk{notation.13.2.10}{Notation\nobreakspace 13.2.10\null }).
\end{definition}

\begin{lemma}[Being flagged-stratified is a local condition]
\label{lem:flfam-flagged-local}
Let $n,k\geq0$, $0\leq r\leq n$, let $P$ be a parameter polytope, let $U\subseteq\R^n\times\DSt{k}\times P$ be open with an open cover $\{U_\alpha\}$, and let $E$ be a partition of $U$ with $(U,E)\in\PLStrat$.
Then $E$ is flagged-stratified with dimension threshold $r$ (\lk{definition.13.2.25}{Definition\nobreakspace 13.2.25\null }, \lk{definition.13.2.13}{Definition\nobreakspace 13.2.13\null }) if and only if $E|_{U_\alpha}$ is for every $\alpha$.
\end{lemma}
\begin{proof}[prf:flfam-flagged-local]
Every $A\in E$ is a connected PL manifold with boundary (\lk{section*.1296}{Proposition\nobreakspace 11.2.31\null \nobreakspace\textup{{\textup  {(i)}}\null }}), so every component of $A\cap U_\alpha$ is open in $A$ and has dimension $\dim A$.
If $E$ is flagged-stratified, it is a naive row germ in $\PLStrat$, hence so is $E|_{U_\alpha}$, which is therefore flagged-stratified (\lk{section*.1466}{Lemma\nobreakspace 13.4.45\null \nobreakspace\textup{{\textup  {(i)}}\null }}, \lk{lemma.13.4.13}{Lemma\nobreakspace 13.4.13\null }, \lk{section*.1408}{Lemma\nobreakspace 13.4.12\null \nobreakspace\textup{{\textup  {(ii)}}\null }}, \lk{lemma.11.2.36}{Lemma\nobreakspace 11.2.36\null }).
The dimension threshold is the same by the first sentence.

Conversely, suppose that every $E|_{U_\alpha}$ is flagged-stratified with dimension threshold $r$.
Each $A\in E$ is covered by open subsets of $A$ over single rows, so $A$ lies over a single row, because it is connected.
For every row $S$ and every $0\leq d\leq n$, the first sentence gives $E_S^{\geq d}\cap U_\alpha=(E|_{U_\alpha})_S^{\geq d}$, so $E_S$ satisfies piecewise open-skeleton submersion (\lk{definition.13.2.19}{Definition\nobreakspace 13.2.19\null }) and has the same dimension threshold.
The partition $E$ is triangulated and satisfies the frontier condition, because it belongs to $\PLStrat$ (\lk{lemma.11.5.3}{Lemma\nobreakspace 11.5.3\null }, \lk{section*.1297}{Proposition\nobreakspace 11.2.31\null \nobreakspace\textup{{\textup  {(ii)}}\null }}).
\end{proof}

\begin{lemma}[Tapered gluing]
\label{lem:flfam-tapered-gluing-proto}
Let $n\geq1$, $k\geq0$, $0\leq r\leq n$, let $P$ be a parameter polytope, put $C=\DSt{k}\times P$ and $C_I=C\times[0,1]$, and let $B\in\ProfOp_{n,k}^{\geq r}(P\times[0,1])$ have common collar width $\eta\in(0,1)$ (\lk{definition.13.8.14}{Definition\nobreakspace 13.8.14\null }).
Let $I\subseteq(1-\eta,1+\eta)$ be an open interval containing two nonempty disjoint open subintervals $I_{\mathrm{act}},I_{\mathrm{stat}}\subseteq I$, and let $\lambda\colon I\times[0,1]\to[0,1]$ be a PL function such that
\[
  \lambda(\rho,s)=s\quad(\rho\in I_{\mathrm{act}}),
  \qquad
  \lambda(\rho,s)=0\quad(\rho\in I_{\mathrm{stat}}),
  \qquad
  \lambda(\rho,0)=0\quad(\rho\in I).
\]
Let $X\subseteq\R^n$ be a polyhedron containing $S_I=\{x\in\R^n:\norm{x}_\infty\in I\}$ as an open subset, on which the PL structures induced by $X$ and by $\R^n$ agree (\lk{definition.11.1.16}{Definition\nobreakspace 11.1.16\null }).
Let $U_{\mathrm{tap}}=S_I\times C_I$, $U_{\mathrm{stat}}=X_{\mathrm{stat}}\times C_I$, and $U_{\mathrm{act}}=X_{\mathrm{act}}\times C_I$ be open subsets of $X\times C_I$ covering $X\times C_I$ (allowing $X_{\mathrm{act}}=\varnothing$).
Assume that $X$ is compact or that $X\times C_I$ has a cover by closed subpolyhedra subordinate to $\{U_{\mathrm{tap}},U_{\mathrm{stat}},U_{\mathrm{act}}\}$, and that:
\begin{enumerate}[label=\textup{(\arabic*)}]
  \item\ilb{item:flfam-tapered-gluing-overlaps}
    $X_{\mathrm{stat}}\cap X_{\mathrm{act}}=\varnothing$, $X_{\mathrm{stat}}\cap S_I\subseteq\{\norm{x}_\infty\in I_{\mathrm{stat}}\}$, and $X_{\mathrm{act}}\cap S_I\subseteq\{\norm{x}_\infty\in I_{\mathrm{act}}\}$;
  \item\ilb{item:flfam-tapered-gluing-stat}
    $F_{\mathrm{stat}}\in\PLStrat$ on $X_{\mathrm{stat}}\times C$ agrees on $(U_J^\epsilon(I,\eta)\cap X_{\mathrm{stat}})\times C$ with $(p_J\times\id_C)^*((B|_{s=0})_J^\epsilon)^\circ$ for every $(J,\epsilon)\in\mathcal F_n$ (\lk{notation.13.8.1}{Notation\nobreakspace 13.8.1\null });
  \item\ilb{item:flfam-tapered-gluing-act}
    when $X_{\mathrm{act}}\neq\varnothing$, $\mathcal F_{\mathrm{act}}\in\PLStrat$ on $U_{\mathrm{act}}$ agrees on $(U_J^\epsilon(I,\eta)\cap X_{\mathrm{act}})\times C_I$ with $(p_J\times\id_{C_I})^*(B_J^\epsilon)^\circ$ for every $(J,\epsilon)\in\mathcal F_n$.
\end{enumerate}
Then:
\begin{enumerate}[label=\textup{(\roman*)}]
  \item\ilb{item:flfam-tapered-gluing-glued}
    There is a unique $\mathcal E\in\PLStrat$ on $X\times C_I$ restricting to $\mathcal T(B,\lambda)$ on $U_{\mathrm{tap}}$ (\lk{construction.13.11.12}{Construction\nobreakspace 13.11.12\null }), to $(F_{\mathrm{stat}}\times[0,1])|_{U_{\mathrm{stat}}}$ on $U_{\mathrm{stat}}$, and to $\mathcal F_{\mathrm{act}}$ on $U_{\mathrm{act}}$.
    If $X^\circ\subseteq X$ is open in $\R^n$, the PL structures induced on $X^\circ$ by $X$ and by $\R^n$ agree, and both $F_{\mathrm{stat}}$ on $(X_{\mathrm{stat}}\cap X^\circ)\times C$ and $\mathcal F_{\mathrm{act}}$ on $(X_{\mathrm{act}}\cap X^\circ)\times C_I$ are flagged-stratified with dimension threshold $r$ (\lk{definition.13.2.25}{Definition\nobreakspace 13.2.25\null }, \lk{definition.13.2.13}{Definition\nobreakspace 13.2.13\null }), then so is $\mathcal E|_{X^\circ\times C_I}$.
  \item\ilb{item:flfam-tapered-gluing-zones}
    For every $(J,\epsilon)\in\mathcal F_n$, $\mathcal E$ restricts to $(p_J\times\id_{C_I})^*(B_J^\epsilon)^\circ$ on $(U_J^\epsilon(I,\eta)\cap\{\norm{x}_\infty\in I_{\mathrm{act}}\})\times C_I$ and to $(p_J\times\id_{C_I})^*(((B|_{s=0})_J^\epsilon)^\circ\times[0,1])$ on $(U_J^\epsilon(I,\eta)\cap\{\norm{x}_\infty\in I_{\mathrm{stat}}\})\times C_I$.
  \item\ilb{item:flfam-tapered-gluing-initial}
    Let $O_0=(S_I\cup X_{\mathrm{stat}})\times C$, and let $F_0\in\PLStrat$ on $X\times C$ restrict to $F_{\mathrm{stat}}$ on $X_{\mathrm{stat}}\times C$ and to $(p_J\times\id_C)^*((B|_{s=0})_J^\epsilon)^\circ$ on $U_J^\epsilon(I,\eta)\times C$ for every $(J,\epsilon)\in\mathcal F_n$.
    Then $(\mathcal E|_{s=0})|_{O_0}=F_0|_{O_0}$.
    If moreover $X_{\mathrm{act}}=\varnothing$ or $\mathcal F_{\mathrm{act}}|_{s=0}=F_0|_{X_{\mathrm{act}}\times C}$, then $\mathcal E|_{s=0}=F_0$ on all of $X\times C$.
  \item\ilb{item:flfam-tapered-gluing-stationary}
    For every subset $S\subseteq C$ with $B|_{S\times[0,1]}=(B|_{S\times\{0\}})\times[0,1]$, every segment $\{(x,c)\}\times[0,1]$ with $(x,c)\in(S_I\cup X_{\mathrm{stat}})\times S$ stays in a single stratum of $\mathcal E$.
    In particular, in the setting of~\lk{section*.1595}{\textup{{\textup  {(iii)}}\null }}, for every $A\subseteq S_I\cup X_{\mathrm{stat}}$ one has $\mathcal E|_{A\times S\times[0,1]}=(F_0|_{A\times S})\times[0,1]$.
\end{enumerate}
\end{lemma}
\begin{proof}[prf:flfam-tapered-gluing-proto]
\emph{Assertions~\lk{section*.1593}{\textup{{\textup  {(i)}}\null }} and~\lk{section*.1594}{\textup{{\textup  {(ii)}}\null }}.}
By \lk{lemma.11.2.40}{Lemma\nobreakspace 11.2.40\null } and \lk{lemma.11.2.37}{Lemma\nobreakspace 11.2.37\null }, $F_{\mathrm{stat}}\times[0,1]\in\PLStrat$ on $U_{\mathrm{stat}}$, and by \lk{section*.1586}{Lemma\nobreakspace 13.11.13\null \nobreakspace\textup{{\textup  {(i)}}\null }}, $\mathcal T(B,\lambda)\in\PLStrat$ on $U_{\mathrm{tap}}$ restricts on every $U_J^\epsilon(I,\eta)\times C_I$ to $\mathcal P_J^\epsilon$, the pullback of $(B_J^\epsilon)^\circ$ along $(x,t,p,s)\mapsto(p_J x,t,p,\lambda(\norm{x}_\infty,s))$.
Where $\norm{x}_\infty\in I_{\mathrm{act}}$, this map is $p_J\times\id_{C_I}$.
Where $\norm{x}_\infty\in I_{\mathrm{stat}}$, it forgets $s$, applies $p_J\times\id_C$, and inserts $s=0$.
The pullback there is the product of $(p_J\times\id_C)^*((B|_{s=0})_J^\epsilon)^\circ$ with the connected factor $[0,1]$ (\lk{section*.1381}{Lemma\nobreakspace 13.3.3\null \nobreakspace\textup{{\textup  {(i)}}\null }}, \lk{section*.1382}{Lemma\nobreakspace 13.3.3\null \nobreakspace\textup{{\textup  {(ii)}}\null }}).
This gives the formulas of~\lk{section*.1594}{\textup{{\textup  {(ii)}}\null }} for $\mathcal T(B,\lambda)$.
By~\lk{section*.1590}{\textup{{\textup  {(1)}}\null }}--\lk{section*.1592}{\textup{{\textup  {(3)}}\null }}, on each open cover $\{U_J^\epsilon(I,\eta)\cap X_{\mathrm{stat}}\}_{(J,\epsilon)}$ of $X_{\mathrm{stat}}\cap S_I$ and $\{U_J^\epsilon(I,\eta)\cap X_{\mathrm{act}}\}_{(J,\epsilon)}$ of $X_{\mathrm{act}}\cap S_I$, $\mathcal T(B,\lambda)$ agrees locally with $F_{\mathrm{stat}}\times[0,1]$ and $\mathcal F_{\mathrm{act}}$, respectively, hence agrees on the full overlaps $U_{\mathrm{stat}}\cap U_{\mathrm{tap}}$ and $U_{\mathrm{act}}\cap U_{\mathrm{tap}}$ by \lk{lemma.13.3.5}{Lemma\nobreakspace 13.3.5\null } and \lk{section*.1296}{Proposition\nobreakspace 11.2.31\null \nobreakspace\textup{{\textup  {(i)}}\null }}.
Since $U_{\mathrm{stat}}\cap U_{\mathrm{act}}=\varnothing$, \lk{lemma.13.3.6}{Lemma\nobreakspace 13.3.6\null } produces a unique $\mathcal E\in\PLStrat$ on $X\times C_I$ with the stated restrictions.

\emph{Flaggedness in~\lk{section*.1593}{\textup{{\textup  {(i)}}\null }}.}
Since the PL structures induced on $X^\circ$ by $X$ and by $\R^n$ agree, $\mathcal E|_{X^\circ\times C_I}\in\PLStrat$ for the open-subset PL structure from $\R^n\times C_I$ (\lk{lemma.11.2.36}{Lemma\nobreakspace 11.2.36\null }, \lk{definition.11.1.16}{Definition\nobreakspace 11.1.16\null }).
By \lk{lemma.13.11.15}{Lemma\nobreakspace 13.11.15\null }, it suffices to consider the restrictions of $\mathcal E$ to the open sets $(S_I\cap X^\circ)\times C_I$, $(X_{\mathrm{stat}}\cap X^\circ)\times C_I$, and $(X_{\mathrm{act}}\cap X^\circ)\times C_I$.
The third restriction is flagged-stratified with dimension threshold $r$ by hypothesis.
The second is as well by \lk{corollary.13.4.44}{Corollary\nobreakspace 13.4.44\null } and \lk{lemma.13.2.17}{Lemma\nobreakspace 13.2.17\null }, because the product of a row chart of $F_{\mathrm{stat}}$ with $\id_{[0,1]}$ is a row chart of the same spatial dimension.
For the first, $\mathcal T(B,\lambda)$ refines the rows, because the maps defining the $\mathcal P_J^\epsilon$ preserve $t$, and it has row charts of spatial dimension at least $r$ (\lk{section*.1587}{Lemma\nobreakspace 13.11.13\null \nobreakspace\textup{{\textup  {(ii)}}\null }}).
The same two results and \lk{lemma.13.11.15}{Lemma\nobreakspace 13.11.15\null } apply.

\emph{Assertion~\lk{section*.1595}{\textup{{\textup  {(iii)}}\null }}.}
At $s=0$, $\lambda(\rho,0)=0$ everywhere on $I$, so $\mathcal E|_{s=0}$ restricts to $F_{\mathrm{stat}}=F_0|_{X_{\mathrm{stat}}\times C}$ on $X_{\mathrm{stat}}\times C$ and to $(p_J\times\id_C)^*((B|_{s=0})_J^\epsilon)^\circ=F_0|_{U_J^\epsilon(I,\eta)\times C}$ on every $U_J^\epsilon(I,\eta)\times C$ (\lk{section*.1381}{Lemma\nobreakspace 13.3.3\null \nobreakspace\textup{{\textup  {(i)}}\null }}).
The strata of $\mathcal E$ are locally polyhedral, so their intersections with $s=0$ are locally polyhedral and have locally connected components (\lk{section*.1296}{Proposition\nobreakspace 11.2.31\null \nobreakspace\textup{{\textup  {(i)}}\null }}, \lk{lemma.11.1.24}{Lemma\nobreakspace 11.1.24\null }).
Applying \lk{lemma.13.3.5}{Lemma\nobreakspace 13.3.5\null } to this open cover of $O_0$ gives $(\mathcal E|_{s=0})|_{O_0}=F_0|_{O_0}$.
If $X_{\mathrm{act}}=\varnothing$, then $O_0=X\times C$; if $\mathcal F_{\mathrm{act}}|_{s=0}=F_0|_{X_{\mathrm{act}}\times C}$, applying \lk{lemma.13.3.5}{Lemma\nobreakspace 13.3.5\null } once more to the open cover $\{O_0,X_{\mathrm{act}}\times C\}$ of $X\times C$ gives $\mathcal E|_{s=0}=F_0$.

\emph{Assertion~\lk{section*.1596}{\textup{{\textup  {(iv)}}\null }}.}
For $(x,c)\in(S_I\cup X_{\mathrm{stat}})\times S$, the segment $\{(x,c)\}\times[0,1]$ stays in a single stratum of $\mathcal E$: on $U_{\mathrm{stat}}$ because $\mathcal E|_{U_{\mathrm{stat}}}=F_{\mathrm{stat}}\times[0,1]$, and on every $U_J^\epsilon(I,\eta)\times C_I\subseteq U_{\mathrm{tap}}$ because $B_J^\epsilon$ is constant in $[0,1]$ over $S$.
Hence every stratum $T\in\mathcal E$ satisfies $T\cap(A\times S\times[0,1])=(T\cap(A\times S\times\{0\}))\times[0,1]$; taking connected components (since $[0,1]$ is connected) and applying~\lk{section*.1595}{\textup{{\textup  {(iii)}}\null }} gives $\mathcal E|_{A\times S\times[0,1]}=(F_0|_{A\times S})\times[0,1]$.
\end{proof}

\begin{lemma}[Normal boundary motion]
\label{lem:flfam-normal-boundary-motion}
Let $n,k\geq0$, $0\leq r\leq n$, and let $P$ be a parameter polytope.
Let $E\in\Norm_{n,k}^{\geq r}(P)$ and let $B\in\ProfOp_{n,k}^{\geq r}(P\times[0,1])$ satisfy $B|_{s=0}=\partial E$.
When $n\geq1$, let $\rho_0\in(0,1)$ be such that $1-\rho_0$ is a collar width of $E$ (\lk{definition.13.8.6}{Definition\nobreakspace 13.8.6\null }) and a common collar width of $B$ (\lk{definition.13.8.14}{Definition\nobreakspace 13.8.14\null }).
Then there exists $\mathcal E\in\Norm_{n,k}^{\geq r}(P\times[0,1])$ with the following properties:
\begin{enumerate}[label=\textup{(\roman*)}]
  \item\ilb{item:flfam-normal-boundary-motion-existence} $\mathcal E|_{s=0}=E$ and $\partial\mathcal E=B$;
  \item\ilb{item:flfam-normal-boundary-motion-stationarity} over every subset $S\subseteq\DSt{k}\times P$ with $B|_{S\times[0,1]}=(B|_{S\times\{0\}})\times[0,1]$, one has $\mathcal E|_{D^n\times S\times[0,1]}=(E|_{D^n\times S})\times[0,1]$;
  \item\ilb{item:flfam-normal-boundary-motion-central-cube} when $n\geq1$, $\mathcal E=E\times[0,1]$ on $[-\rho_0,\rho_0]^n\times\DSt{k}\times P\times[0,1]$.
\end{enumerate}
\end{lemma}
\begin{proof}[prf:flfam-normal-boundary-motion]
For $n=0$, take $\mathcal E=E\times[0,1]$. For $n\geq1$, put $C=\DSt{k}\times P$ and $C_I=C\times[0,1]$.
Put $\eta=1-\rho_0$, fix $\rho_0<\rho_1<\rho_2<\rho_3<1$, set $X=\mathring D^n$, $I=(\rho_0,1)$, $I_{\mathrm{stat}}=(\rho_0,\rho_2)$, $I_{\mathrm{act}}=(\rho_3,1)$, $X_{\mathrm{stat}}=\{\norm{x}_\infty<\rho_2\}$, $X_{\mathrm{act}}=\varnothing$, $F_{\mathrm{stat}}=E|_{X_{\mathrm{stat}}\times C}$, and $\lambda(\rho,s)=\min\{s,\min\{1,(\rho-\rho_2)_+/(\rho_3-\rho_2)\}\}$ (with subordinate closed cover $\{\norm{x}_\infty\leq\rho_1\}\times C_I$ and $\{\rho_1\leq\norm{x}_\infty<1\}\times C_I$).
Condition~\lk{section*.1591}{\textup{{\textup  {(2)}}\null }} holds by \lk{lemma.13.8.8}{Lemma\nobreakspace 13.8.8\null } and $B|_{s=0}=\partial E$.
The partition $F_{\mathrm{stat}}$ is an open restriction of $E^\circ$, so it is flagged-stratified with dimension threshold $r$ (\lk{lemma.13.11.15}{Lemma\nobreakspace 13.11.15\null }).
By \lk{section*.1593}{Lemma\nobreakspace 13.11.16\null \nobreakspace\textup{{\textup  {(i)}}\null }} with $X^\circ=X$, we obtain $\mathcal E_{\mathrm{int}}\in\PLStrat$ on $\mathring D^n\times C_I$, flagged-stratified with dimension threshold $r$.
By \lk{proposition.13.5.3}{Proposition\nobreakspace 13.5.3\null }, \lk{section*.1477}{Lemma\nobreakspace 13.5.4\null \nobreakspace\textup{{\textup  {(ii)}}\null }}, \lk{lemma.13.8.3}{Lemma\nobreakspace 13.8.3\null }, and \lk{section*.1594}{Lemma\nobreakspace 13.11.16\null \nobreakspace\textup{{\textup  {(ii)}}\null }}, $E_{\mathrm{comp}}=(\varrho^n\times\id_{C_I})^*\mathcal E_{\mathrm{int}}$ lies in $\Past^{\geq r}(\FlagR{n}\times C_I)$ with end radius $R_0=\varrho^{-1}(\rho_3)$ and end restrictions $\operatorname{int}(B_J^\epsilon)$, so its closed-cube extension $\mathcal E=\widehat{E_{\mathrm{comp}}}\in\Norm_{n,k}^{\geq r}(P\times[0,1])$ satisfies $\mathcal E^\circ=\mathcal E_{\mathrm{int}}$ and $\partial\mathcal E=B$ (\lk{theorem.13.8.11}{Theorem\nobreakspace 13.8.11\null }, \lk{section*.1542}{Proposition\nobreakspace 13.8.13\null \nobreakspace\textup{{\textup  {(ii)}}\null }}).
By \lk{section*.1595}{Lemma\nobreakspace 13.11.16\null \nobreakspace\textup{{\textup  {(iii)}}\null }} (with $F_0=E^\circ$) and \lk{lemma.13.8.9}{Lemma\nobreakspace 13.8.9\null } on the normal initial slice (\lk{section*.1553}{Theorem\nobreakspace 13.9.1\null \nobreakspace\textup{{\textup  {(iv)}}\null }}), $\mathcal E|_{s=0}=E$; by \lk{section*.1596}{Lemma\nobreakspace 13.11.16\null \nobreakspace\textup{{\textup  {(iv)}}\null }} on $\mathring D^n$ together with $\partial\mathcal E=B$, every vertical parameter segment over such an $S$ lies in one stratum of $\mathcal E$. Taking connected components and using the initial slice gives the product partition over $S$; and $[-\rho_0,\rho_0]^n\subseteq X_{\mathrm{stat}}$ fixes the central cube.
\end{proof}

\begin{lemma}[Agreement of normal families over a parameter subset]
\label{lem:flfam-fibrewise-agreement}
Let $n\geq1$, $k\geq0$, let $P$ be a parameter polytope, put $C=\DSt{k}\times P$, and let $F_1,F_2\in\Norm_{n,k}(P)$ (\lk{definition.13.8.7}{Definition\nobreakspace 13.8.7\null }, or on $2D^n$ as in \lk{definition.13.11.14}{Definition\nobreakspace 13.11.14\null }).
Let $O\subseteq D^n\times C$ (respectively $O\subseteq 2D^n\times C$) be an open subset containing $\partial D^n\times C$ (respectively $\partial(2D^n)\times C$), and let $S\subseteq C$ be a subset.
If $F_1|_O=F_2|_O$ and, for every $b\in S$, $i_b^*F_1=i_b^*F_2$, then $F_1|_{D^n\times S}=F_2|_{D^n\times S}$ (respectively $F_1|_{2D^n\times S}=F_2|_{2D^n\times S}$).
\end{lemma}
\begin{proof}[prf:flfam-fibrewise-agreement]
By rescaling $x\mapsto 2x$ if needed, we work on $D^n\times C$.
Fix strata $T_1\in F_1$ (lying over a row $R_m=\Row_m^k\times P$) and $T_2\in F_2$; we show that $T_1\cap T_2\cap(D^n\times S)$ is open in $T_1\cap(D^n\times S)$.
Let $e\in T_1\cap T_2\cap(D^n\times S)$.

If $e\in O$, then because $T_1$ is a PL manifold with boundary (\lk{section*.1296}{Proposition\nobreakspace 11.2.31\null \nobreakspace\textup{{\textup  {(i)}}\null }}), the connected component of $T_1\cap O$ containing $e$ is an open neighbourhood of $e$ in $T_1$ that is a piece of $F_1|_O=F_2|_O$, hence contained in $T_2$.
If $e\notin O$, then $e\in\mathring D^n\times S$.
Suppose for contradiction that a sequence $y_\nu\in(T_1\setminus T_2)\cap(D^n\times S)$ converges to $e$.
Because $D^n\times C$ is compact, $F_2$ has finitely many strata (\lk{lemma.11.1.12}{Lemma\nobreakspace 11.1.12\null }, \lk{section*.1297}{Proposition\nobreakspace 11.2.31\null \nobreakspace\textup{{\textup  {(ii)}}\null }}); passing to a subsequence lying in $\mathring D^n\times S$ and in a single stratum $T'_2\in F_2\setminus\{T_2\}$ yields $e\in T_2\cap\overline{T'_2}$.
By \lk{section*.1297}{Proposition\nobreakspace 11.2.31\null \nobreakspace\textup{{\textup  {(ii)}}\null }}, we obtain $\dim T_2<\dim T'_2$.
On the other hand, $T_1,T_2,T'_2$ all lie in $\mathring D^n\times R_m$, and for $b=\pr_C(e)\in S\cap R_m$ and $b_\nu=\pr_C(y_\nu)\in S\cap R_m$, \lk{lemma.13.4.47}{Lemma\nobreakspace 13.4.47\null } applied to $F_1^\circ$ and $F_2^\circ$ identifies the dimensions of the strata through $e$ and $y_\nu$ in $i_b^*F_1=i_b^*F_2$ and $i_{b_\nu}^*F_1=i_{b_\nu}^*F_2$ as $\dim T_1-\dim R_m=\dim T_2-\dim R_m$ and $\dim T_1-\dim R_m=\dim T'_2-\dim R_m$, forcing $\dim T_2=\dim T'_2$, a contradiction.

Thus the nonempty sets among $T_1\cap T_2\cap(D^n\times S)$ ($T_2\in F_2$) partition $T_1\cap(D^n\times S)$ into open subsets, so every connected component of $T_1\cap(D^n\times S)$ lies in a single connected component of $T_2\cap(D^n\times S)$ for some $T_2\in F_2$.
By symmetry between $F_1$ and $F_2$, we conclude that $F_1|_{D^n\times S}=F_2|_{D^n\times S}$.
\end{proof}

\begin{lemma}[Boundary motion on the annulus]
\label{lem:flfam-annulus-boundary-motion}
Let $n\geq1$, $k\geq0$, let $P$ be a parameter polytope, and put $C=\DSt{k}\times P$, $C_I=C\times[0,1]$, and $A=2D^n\setminus\mathring D^n$.
Let $E_0\in\Norm_{n,k}(P)$ on $2D^n$ have a two-sided normal collar of width $\eta_0\in(0,1/4)$ around $\partial D^n$, and let $H\in\Norm_{n,k}(P)$ be its face refinement on $D^n$ (\lk{definition.13.11.14}{Definition\nobreakspace 13.11.14\null }).
Let $E_{\mathrm{in}}\in\Norm_{n,k}(P\times[0,1])$ on $D^n$ have boundary profile $B=\partial E_{\mathrm{in}}\in\ProfOp_{n,k}(P\times[0,1])$ with $B|_{s=0}=\partial H$ (\lk{definition.13.8.14}{Definition\nobreakspace 13.8.14\null }).
Then there exists $\mathcal E\in\Norm_{n,k}(P\times[0,1])$ on $2D^n$ with the following properties:
\begin{enumerate}[label=\textup{(\roman*)}]
  \item\ilb{item:flfam-annulus-boundary-motion-inner-two-sided-collar} $\mathcal E$ has a two-sided normal collar around $\partial D^n$, its face refinement on $D^n$ is $E_{\mathrm{in}}$, and $\mathcal E|_{\mathring D^n\times C_I}=E_{\mathrm{in}}^\circ$;
  \item\ilb{item:flfam-annulus-boundary-motion-outer-boundary} $\mathcal E|_{\partial(2D^n)\times C_I}=(E_0|_{\partial(2D^n)\times C})\times[0,1]$;
  \item\ilb{item:flfam-annulus-boundary-motion-initial-partition} $\mathcal E|_{A\times C\times\{0\}}=E_0|_{A\times C}$;
  \item\ilb{item:flfam-annulus-boundary-motion-initial-full} if $E_{\mathrm{in}}|_{s=0}=H$, then $\mathcal E|_{s=0}=E_0$;
  \item\ilb{item:flfam-annulus-boundary-motion-stationarity-fixed-parameters} for every $S\subseteq C$ with $B|_{S\times[0,1]}=(B|_{S\times\{0\}})\times[0,1]$,
  \[
    \mathcal E|_{A\times S\times[0,1]}
    =(E_0|_{A\times S})\times[0,1];
  \]
  \item\ilb{item:flfam-annulus-boundary-motion-stationarity-full} if in addition $E_{\mathrm{in}}|_{D^n\times S\times[0,1]}=(H|_{D^n\times S})\times[0,1]$, then $\mathcal E|_{2D^n\times S\times[0,1]}=(E_0|_{2D^n\times S})\times[0,1]$.
\end{enumerate}
\end{lemma}
\begin{proof}[prf:flfam-annulus-boundary-motion]
Choose $0<\eta\leq\eta_0$ no larger than both a common collar width of $B$ and a normal collar width $\delta_{\mathrm{in}}$ of $E_{\mathrm{in}}$ (\lk{lemma.13.8.15}{Lemma\nobreakspace 13.8.15\null }, \lk{lemma.13.8.8}{Lemma\nobreakspace 13.8.8\null }).
Choose $0<\alpha<\beta<\eta$ and set $X=2D^n$, $I=(1-\alpha,1+\eta)$, $I_{\mathrm{act}}=(1-\alpha,1+\alpha)$, $I_{\mathrm{stat}}=(1+\beta,1+\eta)$, $X_{\mathrm{act}}=\mathring D^n$, $X_{\mathrm{stat}}=\{1+\beta<\norm{x}_\infty\leq2\}$, $\mathcal F_{\mathrm{act}}=E_{\mathrm{in}}^\circ$, $F_{\mathrm{stat}}=E_0|_{X_{\mathrm{stat}}\times C}$, $r=0$, and $\lambda(\rho,s)=\min\{s,\max\{0,\min\{1,(1+\beta-\rho)/(\beta-\alpha)\}\}\}$.
On $U_J^\epsilon(I,\eta)\times C$, the two-sided collar of $E_0$ and $B|_{s=0}=\partial H$ give $E_0=(p_J\times\id_C)^*((B|_{s=0})_J^\epsilon)^\circ$.
On $U_J^\epsilon(I,\eta)\cap\mathring D^n$, the normal coordinates $1-\epsilon_jx_j$ ($j\in J$) lie in $(0,\eta)$, so \lk{lemma.13.8.8}{Lemma\nobreakspace 13.8.8\null } gives $E_{\mathrm{in}}^\circ=(p_J\times\id_{C_I})^*(B_J^\epsilon)^\circ$ there.
These are conditions~\lk{section*.1591}{\textup{{\textup  {(2)}}\null }} and~\lk{section*.1592}{\textup{{\textup  {(3)}}\null }}.

\emph{Normality.}
The restriction of $E_0$ to $\operatorname{int}(2D^n)\times C$ is flagged-stratified, as the image of a flagged-stratified partition under the dilation $x\mapsto2x$ (\lk{proposition.13.5.3}{Proposition\nobreakspace 13.5.3\null }, \lk{section*.1477}{Lemma\nobreakspace 13.5.4\null \nobreakspace\textup{{\textup  {(ii)}}\null }}), and so are its open restrictions (\lk{lemma.13.11.15}{Lemma\nobreakspace 13.11.15\null }).
The partition $E_{\mathrm{in}}^\circ$ is flagged-stratified by \lk{definition.13.8.7}{Definition\nobreakspace 13.8.7\null }.
By \lk{section*.1593}{Lemma\nobreakspace 13.11.16\null \nobreakspace\textup{{\textup  {(i)}}\null }} with $X^\circ=\operatorname{int}(2D^n)$, we obtain $\mathcal E\in\PLStrat$ on $2D^n\times C_I$ whose restriction to $\operatorname{int}(2D^n)\times C_I$ is flagged-stratified.
Over $\{\norm{x}_\infty>1+\beta\}$, the partition $\mathcal E$ is $E_0\times[0,1]$, and the other two open sets do not meet $\partial(2D^n)$.
Hence every point of a stratum $T$ of $\mathcal E$ has a neighbourhood in $T$ that lies in a single open face of $2D^n$ and a single row, and $T$ does as well, because it is connected.
Let $\delta_0$ be a collar width of $E_0$ after rescaling $2D^n$ to $D^n$, and put $\delta=\min\{\delta_0,(1-\beta)/2\}$.
If $u\in D^n$ and $\epsilon u_i>1-\delta$, then $\epsilon(2u_i)>1+\beta$.
The rescaled partition $\mathcal E$ therefore has uniform facet collars of width $\delta$, and $\mathcal E\in\Norm_{n,k}(P\times[0,1])$ on $2D^n$.
Restricting to $\partial(2D^n)$ gives~\lk{section*.1604}{\textup{{\textup  {(ii)}}\null }}.

\emph{The inner cube.}
By \lk{section*.1594}{Lemma\nobreakspace 13.11.16\null \nobreakspace\textup{{\textup  {(ii)}}\null }}, $\mathcal E=(B_J^\epsilon)^\circ\times(-\alpha,\alpha)^J$ on $U_J^\epsilon(I_{\mathrm{act}},\alpha)\times C_I$ for every $(J,\epsilon)\in\mathcal F_n$.
Setting the normal coordinates to zero shows that $\mathcal E$ and $E_{\mathrm{in}}$ have the same restriction to $\mathring D^n_{J,\epsilon}\times C_I$, and $\mathcal E|_{\mathring D^n\times C_I}=\mathcal F_{\mathrm{act}}=E_{\mathrm{in}}^\circ$.
Since $E_{\mathrm{in}}$ refines the open faces of $D^n$, it is the face refinement of $\mathcal E$ on $D^n$.
The product formulas are then the two-sided collar of width $\alpha$, which proves~\lk{section*.1603}{\textup{{\textup  {(i)}}\null }}.

\emph{Initial slice and stationarity.}
Apply \lk{section*.1595}{Lemma\nobreakspace 13.11.16\null \nobreakspace\textup{{\textup  {(iii)}}\null }} with $F_0=E_0$.
It gives~\lk{section*.1605}{\textup{{\textup  {(iii)}}\null }}, since $A\subseteq S_I\cup X_{\mathrm{stat}}$.
If $E_{\mathrm{in}}|_{s=0}=H$, then $\mathcal F_{\mathrm{act}}|_{s=0}=H^\circ=E_0|_{\mathring D^n\times C}$, and it also gives~\lk{section*.1606}{\textup{{\textup  {(iv)}}\null }}.
Assertion~\lk{section*.1607}{\textup{{\textup  {(v)}}\null }} is \lk{section*.1596}{Lemma\nobreakspace 13.11.16\null \nobreakspace\textup{{\textup  {(iv)}}\null }} for $A$.

For~\lk{section*.1608}{\textup{{\textup  {(vi)}}\null }}, put $O_0=(S_I\cup X_{\mathrm{stat}})\times C$.
By \lk{section*.1595}{Lemma\nobreakspace 13.11.16\null \nobreakspace\textup{{\textup  {(iii)}}\null }}, the partitions $\mathcal E|_{s=0}$ and $E_0$ agree on $O_0$.
They agree over $\mathring D^n\times S$ because $E_{\mathrm{in}}|_{D^n\times S\times\{0\}}=H|_{D^n\times S}$ by the inner hypothesis.
Hence $i_b^*(\mathcal E|_{s=0})=i_b^*E_0$ for every $b\in S$ (\lk{lemma.13.3.5}{Lemma\nobreakspace 13.3.5\null }).
The initial slice is normal by \lk{section*.1553}{Theorem\nobreakspace 13.9.1\null \nobreakspace\textup{{\textup  {(iv)}}\null }}, so \lk{lemma.13.11.18}{Lemma\nobreakspace 13.11.18\null } gives $\mathcal E|_{2D^n\times S\times\{0\}}=E_0|_{2D^n\times S}$.
All vertical parameter segments over $S$ in $U_{\mathrm{act}}$ lie in single strata by the inner hypothesis, and the same holds on $U_{\mathrm{tap}}\cup U_{\mathrm{stat}}$ by \lk{section*.1596}{Lemma\nobreakspace 13.11.16\null \nobreakspace\textup{{\textup  {(iv)}}\null }}.
Taking connected components gives the product partition.
\end{proof}

\begin{proposition}[Relative horn lifting for normal families]
\label{prop:flfam-relative-horn-lifting}
Let $n,k\geq0$, $0\leq r\leq n$, $p\geq1$, and $0\leq i\leq p$.
Let $E_K\colon\Lambda_i^p\to\Norm_{n,k}^{\geq r}$ be a horn and let $B\in\ProfOp_{n,k,p}^{\geq r}$ extend $\partial E_K$ (\lk{definition.13.8.14}{Definition\nobreakspace 13.8.14\null }).
\begin{enumerate}[label=\textup{(\roman*)}]
  \item\ilb{item:flfam-relative-horn-lifting-lift} There exists $E\in\Norm_{n,k,p}^{\geq r}$ extending $E_K$ with $\partial E=B$.
  \item\ilb{item:flfam-relative-horn-lifting-constant} If $\delta\colon[k']\to[k]$ is an injective monotone map (in particular, a directed suffix inclusion of \lk{definition.13.11.2}{Definition\nobreakspace 13.11.2\null }), $\alpha=\abs{\delta}\colon\DSt{k'}\to\DSt{k}$, $E_K$ is constant along $\alpha$ with value $E'$ (\lk{definition.13.11.1}{Definition\nobreakspace 13.11.1\null }), and $B$ is constant along $\alpha$ with value $\partial E'$, then $E$ in~\lk{section*.1610}{\textup{{\textup  {(i)}}\null }} may be chosen constant along $\alpha$ with value $E'$.
\end{enumerate}
\end{proposition}
\begin{proof}[prf:flfam-relative-horn-lifting]
For $n=0$, $\Norm_{0,k}^{\geq0}=\Delta^0=\ProfOp_{0,k}^{\geq0}$; assume $n\geq1$.
Let $\operatorname{ret}\colon\Delta^p\to\abs{\Lambda_i^p}$ and $h\colon\Delta^p\times[0,1]\to\Delta^p$ be the horn retraction and deformation homotopy of \lk{construction.13.11.3}{Construction\nobreakspace 13.11.3\null }.
By \lk{section*.1581}{Lemma\nobreakspace 13.11.10\null \nobreakspace\textup{{\textup  {(i)}}\null }}, $E^{\operatorname{ret}}\in\Norm_{n,k,p}^{\geq r}$ extends $E_K$, and $(E^{\operatorname{ret}})_J^\epsilon=(\id\times\operatorname{ret})^*((E_K)_J^\epsilon)$ for every $(J,\epsilon)\in\mathcal F_n$.
Over each facet of the horn, $(E_K)_J^\epsilon$ and $B_J^\epsilon$ restrict to the same normal family, which is finite because it is a locally finite family on a compact space (\lk{section*.1297}{Proposition\nobreakspace 11.2.31\null \nobreakspace\textup{{\textup  {(ii)}}\null }}).
Hence $(E_K)_J^\epsilon$ is the restriction of $B_J^\epsilon$ over $\abs{\Lambda_i^p}$ by \lk{lemma.13.11.9}{Lemma\nobreakspace 13.11.9\null }, and $\partial E^{\operatorname{ret}}=\operatorname{ret}^*B$.
By \lk{section*.1553}{Theorem\nobreakspace 13.9.1\null \nobreakspace\textup{{\textup  {(iv)}}\null }} and \lk{lemma.13.11.4}{Lemma\nobreakspace 13.11.4\null }, facewise pullback along $\id_{\DSt{k}}\times h$ yields $h^*B\in\ProfOp_{n,k}^{\geq r}(\Delta^p\times[0,1])$ with $(h^*B)|_{s=0}=\operatorname{ret}^*B=\partial E^{\operatorname{ret}}$ and $(h^*B)|_{s=1}=B$, stationary on $\abs{\Lambda_i^p}\times[0,1]$.
Choose $\rho_0\in(0,1)$ so that $1-\rho_0$ is both a collar width of $E^{\operatorname{ret}}$ and a common collar width of $h^*B$ (\lk{definition.13.8.7}{Definition\nobreakspace 13.8.7\null }, \lk{lemma.13.8.15}{Lemma\nobreakspace 13.8.15\null }, \lk{lemma.13.8.8}{Lemma\nobreakspace 13.8.8\null }).
Applying \lk{lemma.13.11.17}{Lemma\nobreakspace 13.11.17\null } to $E^{\operatorname{ret}}$ and $h^*B$ produces $\mathcal E\in\Norm_{n,k}^{\geq r}(\Delta^p\times[0,1])$.
By \lk{section*.1598}{Lemma\nobreakspace 13.11.17\null \nobreakspace\textup{{\textup  {(i)}}\null }} and \lk{section*.1599}{Lemma\nobreakspace 13.11.17\null \nobreakspace\textup{{\textup  {(ii)}}\null }} over $\DSt{k}\times\abs{\Lambda_i^p}$, the $s=1$ slice $E=\mathcal E|_{s=1}\in\Norm_{n,k,p}^{\geq r}$ satisfies $\partial E=B$ and extends $E_K$ on $\Lambda_i^p$, proving~\lk{section*.1610}{\textup{{\textup  {(i)}}\null }}.

Now assume the hypotheses of~\lk{section*.1611}{\textup{{\textup  {(ii)}}\null }}.
Restricting $E_K$ to a vertex of $\Lambda_i^p$ shows $E'\in\Norm_{n,k'}^{\geq r}(\{\bullet\})$ (\lk{section*.1553}{Theorem\nobreakspace 13.9.1\null \nobreakspace\textup{{\textup  {(iv)}}\null }}), so $\partial E'$ is defined.
By \lk{section*.1582}{Lemma\nobreakspace 13.11.10\null \nobreakspace\textup{{\textup  {(ii)}}\null }}, $(\alpha\times\id_{\Delta^p})^*E^{\operatorname{ret}}=E'\times\Delta^p$.
Since $h$ acts only on $\Delta^p$, \lk{lemma.13.3.3}{Lemma\nobreakspace 13.3.3\null }\lk{section*.1382}{\textup{{\textup  {(ii)}}\null }},\lk{section*.1384}{\textup{{\textup  {(iv)}}\null }} give
\[
  (\alpha\times\id_{\Delta^p\times[0,1]})^*(h^*B)
  =h^*(\partial E'\times\Delta^p)
  =\partial E'\times\Delta^p\times[0,1].
\]
Since $\delta$ is injective, $\alpha$ is a face inclusion, so $h^*B$ is stationary in $s$ over $S=\alpha(\DSt{k'})\times\Delta^p$.
By \lk{section*.1599}{Lemma\nobreakspace 13.11.17\null \nobreakspace\textup{{\textup  {(ii)}}\null }}, $\mathcal E|_{D^n\times S\times[0,1]}=(E^{\operatorname{ret}}|_{D^n\times S})\times[0,1]$, so base change along $\alpha\times\id_{\Delta^p}$ gives $(\alpha\times\id_{\Delta^p})^*E=(\alpha\times\id_{\Delta^p})^*E^{\operatorname{ret}}=E'\times\Delta^p$, proving~\lk{section*.1611}{\textup{{\textup  {(ii)}}\null }}.
\end{proof}

\begin{theorem}[The boundary Kan fibration]
\label{thm:flfam-normal-boundary-kan}
For every $n,k\geq0$ and every $0\leq r\leq n$:
\begin{enumerate}[label=\textup{(\roman*)}]
  \item\ilb{item:flfam-normal-boundary-kan-map-fibration} the boundary map $\partial\colon\Norm_{n,k}^{\geq r}\to\ProfOp_{n,k}^{\geq r}$ (\lk{definition.13.8.14}{Definition\nobreakspace 13.8.14\null }, \lk{construction.13.9.3}{Construction\nobreakspace 13.9.3\null }) is a Kan fibration between Kan complexes;
  \item\ilb{item:flfam-normal-boundary-kan-matching-fibrations-diagram} the diagram $(J,\epsilon)\mapsto\Norm_{n-\abs{J},k}^{\geq r_J}$ on the finite inverse category $\mathcal F_n$ (with strictly decreasing degree $n-\abs{J}$) satisfies the matching-fibration hypothesis of \lk{theorem.13.1.3}{Theorem\nobreakspace 13.1.3\null }, and its strict limit $\ProfOp_{n,k}^{\geq r}$ computes the homotopy limit of $(J,\epsilon)\mapsto\Norm_{n-\abs{J},k}^{\geq r_J}$ in $\Spa$.
\end{enumerate}
\end{theorem}
\begin{proof}[prf:flfam-normal-boundary-kan]
By \lk{lemma.13.11.10}{Lemma\nobreakspace 13.11.10\null }\lk{section*.1581}{\textup{{\textup  {(i)}}\null }},\lk{section*.1583}{\textup{{\textup  {(iii)}}\null }}, both $\Norm_{n,k}^{\geq r}$ and $\ProfOp_{n,k}^{\geq r}$ are Kan complexes, and by \lk{section*.1610}{Proposition\nobreakspace 13.11.20\null \nobreakspace\textup{{\textup  {(i)}}\null }}, $\partial\colon\Norm_{n,k}^{\geq r}\to\ProfOp_{n,k}^{\geq r}$ is a Kan fibration, proving~\lk{section*.1613}{\textup{{\textup  {(i)}}\null }} for all $n,k\geq0$ and $0\leq r\leq n$.
On $\mathcal F_n$ with strictly decreasing degree $(J,\epsilon)\mapsto n-\abs{J}$, the nonidentity outgoing arrows from $(J,\epsilon)$ correspond to $\mathcal F_{n-\abs{J}}$ with thresholds $(r_J)_{K^{\setminus J}}=r_{J\cup K}$ (\lk{section*.1509}{Lemma\nobreakspace 13.6.6\null \nobreakspace\textup{{\textup  {(ii)}}\null }}).
The matching map at $(J,\epsilon)$ is therefore $\partial\colon\Norm_{n-\abs{J},k}^{\geq r_J}\to\ProfOp_{n-\abs{J},k}^{\geq r_J}$, a Kan fibration between Kan complexes by~\lk{section*.1613}{\textup{{\textup  {(i)}}\null }}.
By \lk{theorem.13.1.3}{Theorem\nobreakspace 13.1.3\null }, $\ProfOp_{n,k}^{\geq r}$ represents the derived limit in $\Spa$, proving~\lk{section*.1614}{\textup{{\textup  {(ii)}}\null }}.
\end{proof}

\begin{corollary}[The compact boundary map is a Kan fibration]
\label{cor:flfam-compact-boundary-kan}
For every $n\geq1$, $k\geq0$, and $0\leq r\leq n$, the boundary map
\[
  \partial\colon\Past^{\geq r}(\FlagR{n}\times\DSt{k}\times\Delta^\bullet)
  \longrightarrow
  \partial\Past^{\geq r}(\FlagR{n}\times\DSt{k}\times\Delta^\bullet)
\]
(\lk{definition.13.6.13}{Definition\nobreakspace 13.6.13\null }, \lk{construction.13.9.2}{Construction\nobreakspace 13.9.2\null }) is a Kan fibration between Kan complexes, and the strict limit defining $\partial\Past^{\geq r}(\FlagR{n}\times\DSt{k}\times\Delta^\bullet)$ computes the homotopy limit in $\Spa$.
\end{corollary}
\begin{proof}[prf:flfam-compact-boundary-kan]
Transport \lk{theorem.13.11.21}{Theorem\nobreakspace 13.11.21\null } along the bisimplicial isomorphisms of \lk{corollary.13.9.4}{Corollary\nobreakspace 13.9.4\null }.
\end{proof}

\needspace{5\baselineskip}
\section{Marked and angular boundaries}\label{sec:flfam-angular-boundaries}

This section constructs the marked boundary $\partial_{\mathrm{mk}}(B)$ and angular boundary $\Ang(B)$ of a normal boundary profile $B$, used to build radial cones and collars in \lk{chapter.15}{Chapter\nobreakspace 15\null }.

\begin{construction}[Marked boundary and angular boundary]
\label{con:flfam-collar-germ}
Let $n\geq1$, $k\geq0$, let $P$ be a parameter polytope, put $C=\DSt{k}\times P$, let $B=(B_J^\epsilon)_{(J,\epsilon)\in\mathcal F_n}\in\ProfOp_{n,k}(P)$ (\lk{definition.13.8.14}{Definition\nobreakspace 13.8.14\null }), and let $\delta\in(0,1)$ be a common collar width of $B$.
For every $(J,\epsilon)\in\mathcal F_n$, put $m=n-\abs{J}$ (interpreting $\mathring D^0=\{0\}$ and $(B_J^\epsilon)^\circ=C$ with its row stratification when $m=0$), and use the boundary corner neighbourhood $U_J^\epsilon(\partial,\delta)$ of \lk{notation.13.8.1}{Notation\nobreakspace 13.8.1\null }.
Write $\partial([0,\delta)^J)=\{w\in[0,\delta)^J:\min_{j\in J}w_j=0\}$ with one stratum, and write $\partial([0,\delta)_{\mathrm{st}}^J)$ for the same set stratified into the orthant strata $O_K=\{w\in[0,\delta)^J:w_K=0,\ w_{J\setminus K}>0\}$ over all nonempty $K\subseteq J$.
\begin{enumerate}[label=\textup{(\arabic*)}]
  \item\ilb{item:flfam-collar-germ-marked} The \emph{marked boundary} $\partial_{\mathrm{mk}}(B)$ is the partition of $\partial D^n\times C$ into the pieces $(\zeta_J^\epsilon\times\id_C)(S_0)$ over all $(J,\epsilon)\in\mathcal F_n$ and all strata $S_0$ of $(B_J^\epsilon)^\circ$ (\lk{notation.13.8.1}{Notation\nobreakspace 13.8.1\null }).
  \item\ilb{item:flfam-collar-germ-local} For every $(J,\epsilon)\in\mathcal F_n$, the \emph{local angular partition} $A_J^\epsilon(\delta)$ of $U_J^\epsilon(\partial,\delta)\times C$ consists of the images under $\kappa_J^\epsilon\times\id_C$ of the sets $S_0\times\partial([0,\delta)^J)$ over all strata $S_0$ of $(B_J^\epsilon)^\circ$.
  \item\ilb{item:flfam-collar-germ-angular} The \emph{angular boundary} $\Ang(B)$ is the partition of $\partial D^n\times C$ into the equivalence classes of the equivalence relation generated by lying in a common piece of some $A_J^\epsilon(\delta)$ ($(J,\epsilon)\in\mathcal F_n$).
\end{enumerate}
\end{construction}

\begin{lemma}[The angular boundary is a conically-PL stratification]
\label{lem:flfam-angular-boundary-gluing}
Let $n\geq1$, $k\geq0$, let $P$ be a parameter polytope, put $C=\DSt{k}\times P$, let $B=(B_J^\epsilon)_{(J,\epsilon)\in\mathcal F_n}\in\ProfOp_{n,k}(P)$ (\lk{definition.13.8.14}{Definition\nobreakspace 13.8.14\null }), and let $\delta\in(0,1)$ be a common collar width of $B$.
\begin{enumerate}[label=\textup{(\roman*)}]
  \item\ilb{item:flfam-angular-germ-gluing} For all $(J,\epsilon),(K,\eta)\in\mathcal F_n$, the local angular partitions $A_J^\epsilon(\delta)$ and $A_K^\eta(\delta)$ (\lk{construction.13.12.1}{Construction\nobreakspace 13.12.1\null }) belong to $\PLStrat$ and agree on $(U_J^\epsilon(\partial,\delta)\cap U_K^\eta(\partial,\delta))\times C$.
  The glued partition $\Ang(B)$ belongs to $\PLStrat$, is the unique object of $\PLStrat$ on $\partial D^n\times C$ satisfying $\Ang(B)|_{U_J^\epsilon(\partial,\delta)\times C}=A_J^\epsilon(\delta)$ for every $(J,\epsilon)\in\mathcal F_n$, and does not depend on the choice of common collar width $\delta$.
  \item\ilb{item:flfam-angular-germ-local} For every $(J,\epsilon)\in\mathcal F_n$, with $m=n-\abs{J}$, the restriction of $\kappa_J^\epsilon\times\id_C$ to $\mathring D^m\times\partial([0,\delta)^J)\times C$ is an affine PL homeomorphism onto $U_J^\epsilon(\partial,\delta)\times C$ inducing identifications
  \begin{equations*}[rL]
    \partial_{\mathrm{mk}}(B)\big|_{U_J^\epsilon(\partial,\delta)\times C}
    &\cong(B_J^\epsilon)^\circ\times\partial\bigl([0,\delta)_{\mathrm{st}}^J\bigr),\\
    \Ang(B)\big|_{U_J^\epsilon(\partial,\delta)\times C}
    &\cong(B_J^\epsilon)^\circ\times\partial\bigl([0,\delta)^J\bigr).
  \end{equations*}
  In particular, $\partial_{\mathrm{mk}}(B)\in\PLStrat$.
\end{enumerate}
\end{lemma}
\begin{proof}[prf:flfam-angular-boundary-gluing]
For every $(J,\epsilon)\in\mathcal F_n$ with $m=n-\abs{J}$, a point $\kappa_J^\epsilon(y,w)$ ($y\in\mathring D^m$, $w\in[0,\delta)^J$) has coordinates $\abs{y_\ell}<1$ ($\ell\notin J$) and $\epsilon_j x_j=1-w_j\in(1-\delta,1]$ ($j\in J$).
Hence $\kappa_J^\epsilon(y,w)\in\partial D^n$ if and only if $\min_{j\in J}w_j=0$, so $\kappa_J^\epsilon$ restricts to an affine PL homeomorphism $\mathring D^m\times\partial([0,\delta)^J)\xrightarrow{\cong}U_J^\epsilon(\partial,\delta)$ (\lk{section*.1530}{Lemma\nobreakspace 13.8.2\null \nobreakspace\textup{{\textup  {(ii)}}\null }}).

\emph{Assertion~\lk{section*.1620}{\textup{{\textup  {(i)}}\null }}.}
Under $\kappa_J^\epsilon\times\id_C$, the map $p_J\times\id_C\colon U_J^\epsilon(\partial,\delta)\times C\to\mathring D^m\times C$ corresponds to the projection $\pr_{\mathring D^m\times C}$.
Because $\partial([0,\delta)^J)$ is star-shaped at $0$ and hence connected, \lk{section*.1382}{Lemma\nobreakspace 13.3.3\null \nobreakspace\textup{{\textup  {(ii)}}\null }} identifies $A_J^\epsilon(\delta)=(p_J\times\id_C)^*(B_J^\epsilon)^\circ$.
Applying \lk{lemma.13.11.11}{Lemma\nobreakspace 13.11.11\null } with $X=\partial D^n$, $C'=C$, and $\psi=\pr_C$ (noting $V_J^\epsilon=U_J^\epsilon(\partial,\delta)$) shows that $A_J^\epsilon(\delta)$ and $A_K^\eta(\delta)$ coincide on $(U_J^\epsilon(\partial,\delta)\cap U_K^\eta(\partial,\delta))\times C$ for all $(J,\epsilon),(K,\eta)\in\mathcal F_n$.

For every $(J,\epsilon)\in\mathcal F_n$, we have $(B_J^\epsilon)^\circ\in\PLStrat$ (\lk{lemma.11.2.36}{Lemma\nobreakspace 11.2.36\null }), and $\partial([0,\delta)^J)$ is an open subset of $\partial([0,\infty)^J)\simeq_{\PL}\R^{\abs{J}-1}$ (\lk{lemma.13.4.24}{Lemma\nobreakspace 13.4.24\null }), so $(B_J^\epsilon)^\circ\times\partial([0,\delta)^J)\in\PLStrat$ (\lk{lemma.11.2.37}{Lemma\nobreakspace 11.2.37\null }); hence $A_J^\epsilon(\delta)\in\PLStrat$ by \lk{section*.1383}{Lemma\nobreakspace 13.3.3\null \nobreakspace\textup{{\textup  {(iii)}}\null }}.
Every $x\in\partial D^n$ lies in $U_J^\epsilon(\partial,\delta)$ for $J=\{j:\abs{x_j}=1\}\neq\varnothing$ and $\epsilon_j=\operatorname{sgn}(x_j)$, so the open sets $U_J^\epsilon(\partial,\delta)\times C$ cover the compact polyhedron $\partial D^n\times C$.
By \lk{lemma.13.3.6}{Lemma\nobreakspace 13.3.6\null }, $\Ang(B)$ belongs to $\PLStrat$ and is the unique object of $\PLStrat$ on $\partial D^n\times C$ restricting to $A_J^\epsilon(\delta)$ on every $U_J^\epsilon(\partial,\delta)\times C$.
If $\delta'\in(0,\delta)$ is another common collar width, then on every $U_J^\epsilon(\partial,\delta')\times C\subseteq U_J^\epsilon(\partial,\delta)\times C$, the restriction of $A_J^\epsilon(\delta)$ equals $A_J^\epsilon(\delta')$ because every $S_0\times\partial([0,\delta')^J)$ is connected; uniqueness therefore shows that $\delta$ and $\delta'$ define the same partition $\Ang(B)$.
For arbitrary common collar widths $\delta_1,\delta_2\in(0,1)$, comparing both with $\min\{\delta_1,\delta_2\}$ proves independence of $\delta$.

\emph{Assertion~\lk{section*.1621}{\textup{{\textup  {(ii)}}\null }}.}
The second identification is $\Ang(B)|_{U_J^\epsilon(\partial,\delta)\times C}=A_J^\epsilon(\delta)$ from~\lk{section*.1620}{\textup{{\textup  {(i)}}\null }}.
For the first, fix $(J,\epsilon)\in\mathcal F_n$.
Every point $x\in U_J^\epsilon(\partial,\delta)$ lies on the open face $\mathring D^n_{K,\epsilon|_K}$ for $K=\{j:\abs{x_j}=1\}\subseteq J$ ($K\neq\varnothing$).
If $K=J$, then $O_J=\{0\}$, and the pieces of $\partial_{\mathrm{mk}}(B)$ over this face are the images of the sets $S_0\times O_J$ by definition.
Suppose that $K\subsetneq J$, and put $(L',\lambda')=((J\setminus K)^{\setminus K},(\epsilon|_{J\setminus K})^{\setminus K})$ (\lk{section*.1505}{Notation\nobreakspace 13.6.1\null \nobreakspace\textup{{\textup  {(3)}}\null }}).
By compatibility of $B$ and simultaneous collars (\lk{definition.13.8.14}{Definition\nobreakspace 13.8.14\null }, \lk{lemma.13.8.8}{Lemma\nobreakspace 13.8.8\null }), we have $(\kappa_{L'}^{\lambda'}\times\id_C)^*B_K^{\epsilon|_K}=B_J^\epsilon\times[0,\delta)_{\mathrm{st}}^{L'}$.
Hence the pieces of $\partial_{\mathrm{mk}}(B)|_{U_J^\epsilon(\partial,\delta)\times C}$ contained in $\mathring D^n_{K,\epsilon|_K}\times C$ are the images under $\kappa_J^\epsilon\times\id_C$ of the connected sets $S_0\times O_K$ over all strata $S_0$ of $(B_J^\epsilon)^\circ$ (\lk{section*.1381}{Lemma\nobreakspace 13.3.3\null \nobreakspace\textup{{\textup  {(i)}}\null }}).
This gives the first identification.
Since $\partial([0,\delta)_{\mathrm{st}}^J)\in\PLStrat$ (\lk{section*.1327}{Lemma\nobreakspace 11.4.8\null \nobreakspace\textup{{\textup  {(iii)}}\null }}, \lk{lemma.11.2.36}{Lemma\nobreakspace 11.2.36\null }), each restriction $\partial_{\mathrm{mk}}(B)|_{U_J^\epsilon(\partial,\delta)\times C}$ belongs to $\PLStrat$ (\lk{proposition.11.4.3}{Proposition\nobreakspace 11.4.3\null }, \lk{section*.1383}{Lemma\nobreakspace 13.3.3\null \nobreakspace\textup{{\textup  {(iii)}}\null }}).
These restrictions agree on overlaps by \lk{section*.1381}{Lemma\nobreakspace 13.3.3\null \nobreakspace\textup{{\textup  {(i)}}\null }}, so \lk{lemma.13.3.6}{Lemma\nobreakspace 13.3.6\null } yields $F\in\PLStrat$ on compact $\partial D^n\times C$ matching $\partial_{\mathrm{mk}}(B)$ on every $U_J^\epsilon(\partial,\delta)\times C$.
Since every piece of $\partial_{\mathrm{mk}}(B)$ is the affine image of a PL manifold with boundary (\lk{section*.1296}{Proposition\nobreakspace 11.2.31\null \nobreakspace\textup{{\textup  {(i)}}\null }}), hence connected and locally connected, \lk{lemma.13.3.5}{Lemma\nobreakspace 13.3.5\null } yields $\partial_{\mathrm{mk}}(B)=F\in\PLStrat$.
\end{proof}

\begin{proposition}[Incidence characterization of the angular boundary]
\label{prop:flfam-angular-incidence}
Let $n\geq1$, $k\geq0$, let $P$ be a parameter polytope, put $C=\DSt{k}\times P$, and let $B=(B_J^\epsilon)_{(J,\epsilon)\in\mathcal F_n}\in\ProfOp_{n,k}(P)$ (\lk{definition.13.8.14}{Definition\nobreakspace 13.8.14\null }).
For every row $R_{\mathrm{row}}=\Row_d^k\times P$ ($0\leq d\leq k$), the strata of $\Ang(B)$ over $R_{\mathrm{row}}$ (\lk{construction.13.12.1}{Construction\nobreakspace 13.12.1\null }) are the connected components of the unions of the equivalence classes of pieces of $\partial_{\mathrm{mk}}(B)$ over $R_{\mathrm{row}}$ generated by
\[
  S\subseteq\overline{S'},
  \qquad
  \sigma_S\neq\sigma_{S'},
  \qquad
  \dim S-\dim(\sigma_S\times R_{\mathrm{row}})=\dim S'-\dim(\sigma_{S'}\times R_{\mathrm{row}}),
\]
where for every piece $S$ of $\partial_{\mathrm{mk}}(B)$, $\sigma_S$ denotes the open face of $\partial D^n$ containing $\pr_{\partial D^n}(S)$.
In particular, every stratum of $\Ang(B)$ is a union of pieces of $\partial_{\mathrm{mk}}(B)$.
\end{proposition}
\begin{proof}[prf:flfam-angular-incidence]
Choose a common collar width $\delta\in(0,1)$ of $B$ (\lk{lemma.13.8.15}{Lemma\nobreakspace 13.8.15\null }).
Fix a row $R_{\mathrm{row}}=\Row_d^k\times P$ ($0\leq d\leq k$), let $\mathcal A$ be the set of strata of $\Ang(B)$ over $R_{\mathrm{row}}$, and let $\mathcal A^{\mathrm{rel}}$ be the partition defined in the statement.
Every $B_J^\epsilon$ has finitely many strata since $D^{n-\abs{J}}\times C$ is compact (\lk{lemma.11.1.12}{Lemma\nobreakspace 11.1.12\null }, \lk{section*.1297}{Proposition\nobreakspace 11.2.31\null \nobreakspace\textup{{\textup  {(ii)}}\null }}).

\emph{Step~1: every piece of $\partial_{\mathrm{mk}}(B)$ over $R_{\mathrm{row}}$ lies in one stratum of $\mathcal A$.}
Every piece $S=(\zeta_J^\epsilon\times\id_C)(S_0)$ over $R_{\mathrm{row}}$ is connected and lies in $U_J^\epsilon(\partial,\delta)\times C$, where it is the image of $S_0\times O_J\subseteq S_0\times\partial([0,\delta)^J)$; hence $S$ lies in a single stratum of $\mathcal A$ by \lk{section*.1621}{Lemma\nobreakspace 13.12.2\null \nobreakspace\textup{{\textup  {(ii)}}\null }}.

\emph{Step~2: every member of $\mathcal A^{\mathrm{rel}}$ lies in one stratum of $\mathcal A$.}
Let $S,S'$ be pieces of $\partial_{\mathrm{mk}}(B)$ over $R_{\mathrm{row}}$ satisfying $S\subseteq\overline{S'}$, $\sigma_S\neq\sigma_{S'}$, and $\dim S-\dim(\sigma_S\times R_{\mathrm{row}})=\dim S'-\dim(\sigma_{S'}\times R_{\mathrm{row}})$.
Write $\sigma_S=\mathring D^n_{J,\epsilon}$ and $\sigma_{S'}=\mathring D^n_{K,\eta}$ with $m=n-\abs{J}$.
Because $\sigma_S\subseteq\overline{\sigma_{S'}}$ and $\sigma_S\neq\sigma_{S'}$, we have $K\subsetneq J$ and $\eta=\epsilon|_K$.
By \lk{section*.1621}{Lemma\nobreakspace 13.12.2\null \nobreakspace\textup{{\textup  {(ii)}}\null }}, $S$ is the image under $\kappa_J^\epsilon\times\id_C$ of $S_0\times O_J$ for a stratum $S_0$ of $(B_J^\epsilon)^\circ$, and $S'\cap(U_J^\epsilon(\partial,\delta)\times C)$ is the union of the images of $S'_0\times O_K$ over a finite set $\Sigma'$ of strata $S'_0$ of $(B_J^\epsilon)^\circ$.
Each such image is a connected component of the open subset $S'\cap(U_J^\epsilon(\partial,\delta)\times C)$ of the PL manifold with boundary $S'$ (\lk{section*.1296}{Proposition\nobreakspace 11.2.31\null \nobreakspace\textup{{\textup  {(i)}}\null }}), hence is open in $S'$; therefore $\dim S'=\dim S'_0+\abs{J\setminus K}$.
Since $\dim(\sigma_{S'}\times R_{\mathrm{row}})=m+\abs{J\setminus K}+\dim R_{\mathrm{row}}$ and $\dim(\sigma_S\times R_{\mathrm{row}})=m+\dim R_{\mathrm{row}}$, equal relative codimensions force $\dim S'_0=\dim S_0$ for every $S'_0\in\Sigma'$.
Since $U_J^\epsilon(\partial,\delta)\times C$ is open around $S$ and $S\subseteq\overline{S'}$, the stratum $S_0$ meets $\overline{S'_0}$ for some $S'_0\in\Sigma'$.
In $(B_J^\epsilon)^\circ\in\PLStrat$, equal dimensions force $S'_0=S_0$ (\lk{section*.1297}{Proposition\nobreakspace 11.2.31\null \nobreakspace\textup{{\textup  {(ii)}}\null }}).
Thus $S$ and $S'$ both meet the image of the connected set $S_0\times\partial([0,\delta)^J)$, which lies in one stratum $M\in\mathcal A$; by Step~1, both $S$ and $S'$ lie in $M$.
Hence every equivalence class of the generating relation lies in one stratum of $\mathcal A$, and therefore every member of $\mathcal A^{\mathrm{rel}}$ lies in one stratum of $\mathcal A$.

\emph{Step~3: every stratum of $\mathcal A$ belongs to $\mathcal A^{\mathrm{rel}}$.}
Let $M\in\mathcal A$, so $M$ is a connected PL manifold with boundary (\lk{section*.1296}{Proposition\nobreakspace 11.2.31\null \nobreakspace\textup{{\textup  {(i)}}\null }}), hence locally connected.
By Step~2, $M$ is partitioned into the members $N\in\mathcal A^{\mathrm{rel}}$ contained in $M$.
Fix such $N\subseteq M$ and $x\in N$.
Choose $(J,\epsilon)\in\mathcal F_n$ with $x\in U_J^\epsilon(\partial,\delta)\times C$, and let $L$ be the connected component of $M\cap(U_J^\epsilon(\partial,\delta)\times C)$ containing $x$.
Because $M$ is locally connected and $U_J^\epsilon(\partial,\delta)\times C$ is open, $L$ is an open neighbourhood of $x$ in $M$.
By \lk{section*.1621}{Lemma\nobreakspace 13.12.2\null \nobreakspace\textup{{\textup  {(ii)}}\null }}, $L$ is the image under $\kappa_J^\epsilon\times\id_C$ of $S_0\times\partial([0,\delta)^J)$ for a stratum $S_0$ of $(B_J^\epsilon)^\circ$.
Write $S$ for the piece of $\partial_{\mathrm{mk}}(B)$ given by the image of $S_0\times O_J$, and for every nonempty $K\subsetneq J$ write $S'_K$ for the piece of $\partial_{\mathrm{mk}}(B)$ containing the image of $S_0\times O_K$.
Then $S\subseteq\overline{S'_K}$, $\sigma_S\neq\sigma_{S'_K}$, and as in Step~2 we have $\dim S'_K=\dim S_0+\abs{J\setminus K}$, so $S$ and $S'_K$ have equal relative codimension and are equivalent in the generating relation.
Hence $L$ lies in a single equivalence class of pieces; since $L$ is connected and contains $x\in N$, we have $L\subseteq N$.
Therefore every member $N\in\mathcal A^{\mathrm{rel}}$ contained in $M$ is open in $M$.
Because $M$ is connected, $M$ consists of a single member of $\mathcal A^{\mathrm{rel}}$.
Hence $\mathcal A=\mathcal A^{\mathrm{rel}}$.
Finally, since every piece of $\partial_{\mathrm{mk}}(B)$ is connected, every stratum of $\Ang(B)$ is a union of pieces of $\partial_{\mathrm{mk}}(B)$.
\end{proof}

\needspace{12\baselineskip}
\begin{lemma}[Splitting, base change, and dimension bounds for angular boundaries]
\label{lem:flfam-boundary-angular}
Let $n\geq1$, $k,p\geq0$, and $B=(B_J^\epsilon)_{(J,\epsilon)\in\mathcal F_n}\in\ProfOp_{n,k,p}$ (\lk{definition.13.8.14}{Definition\nobreakspace 13.8.14\null }).
\begin{enumerate}[label=\textup{(\roman*)}]
  \item\ilb{item:flfam-boundary-angular-external-trivialization-physical} For every $q_*\in\Delta^p$, there exists a face-preserving stratified PL isomorphism $G^\partial\colon\partial_{\mathrm{mk}}(B|_{q_*})\times\Delta^p\xrightarrow{\cong}\partial_{\mathrm{mk}}(B)$ over $\DSt{k}\times\Delta^p$ with $G^\partial(-,q_*)=\id$, carrying $\Ang(B|_{q_*})\times\Delta^p$ onto $\Ang(B)$.
  \item\ilb{item:flfam-boundary-angular-base-change-physical-boundaries} For every row-preserving PL map $g\colon\DSt{\ell}\times\Delta^{p'}\to\DSt{k}\times\Delta^p$, one has $g^*B\in\ProfOp_{n,\ell,p'}$, $\partial_{\mathrm{mk}}(g^*B)=g^*\partial_{\mathrm{mk}}(B)$, and $\Ang(g^*B)=g^*\Ang(B)$.
  In particular, when $k\geq1$ and $\delta^0\colon[k-1]\to[k]$ is the coface map $i\mapsto i+1$ (\lk{definition.11.4.4}{Definition\nobreakspace 11.4.4\null }, \lk{lemma.11.4.9}{Lemma\nobreakspace 11.4.9\null }), $\Ang(\abs{\delta^0}^*B)=\abs{\delta^0}^*\Ang(B)$.
  \item\ilb{item:flfam-boundary-angular-tail-dimension-bounds-strata} For every $(\theta,t,q)\in\partial D^n\times\Row_m^k\times\Delta^p$ with active face set $J=\{j\in\{1,\ldots,n\}:\abs{\theta_j}=1\}$, the stratum $L$ of $\Ang(B)$ through $(\theta,t,q)$ has relative spatial dimension $a=\dim L-\dim(\Row_m^k\times\Delta^p)$ satisfying
  \[
    n-\min J\leq a\leq n-1,
    \qquad
    J\cup\{\min J,\ldots,n\}\subseteq\{n-a,\ldots,n\}.
  \]
\end{enumerate}
\end{lemma}
\begin{proof}[prf:flfam-boundary-angular]
Choose a common collar width $\delta\in(0,1)$ of $B$ (\lk{lemma.13.8.15}{Lemma\nobreakspace 13.8.15\null }).

\emph{Assertion~\lk{section*.1624}{\textup{{\textup  {(i)}}\null }}.}
Multiplying the normalized face-preserving external splittings of $B_J^\epsilon$ (\lk{section*.1556}{Proposition\nobreakspace 13.10.1\null \nobreakspace\textup{{\textup  {(i)}}\null }}) by $\id_{\partial([0,\delta)_{\mathrm{st}}^J)}$ supplies via \lk{section*.1621}{Lemma\nobreakspace 13.12.2\null \nobreakspace\textup{{\textup  {(ii)}}\null }} charts showing that $\partial_{\mathrm{mk}}(B)\to\Delta^p$ has local products preserving $\pr_{\Delta^k}$, all pieces, and all open faces (\lk{definition.12.1.1}{Definition\nobreakspace 12.1.1\null }).
Applying \lk{theorem.12.1.12}{Theorem\nobreakspace 12.1.12\null } with \lk{lemma.12.1.5}{Lemma\nobreakspace 12.1.5\null } yields $G^\partial$ normalized at $q_*$, which preserves pieces, open faces, and relative dimensions, hence preserves the generating relation of \lk{proposition.13.12.3}{Proposition\nobreakspace 13.12.3\null }.
Because $\Delta^p$ is connected, $G^\partial$ carries $\Ang(B|_{q_*})\times\Delta^p$ onto $\Ang(B)$.

\emph{Assertion~\lk{section*.1625}{\textup{{\textup  {(ii)}}\null }}.}
Base change preserves $\Norm_{n-\abs{J},k}^{\geq r_J}(\Delta^p)$ and commutes with every $\kappa_J^\epsilon$ (\lk{section*.1553}{Theorem\nobreakspace 13.9.1\null \nobreakspace\textup{{\textup  {(iv)}}\null }}, \lk{section*.1384}{Lemma\nobreakspace 13.3.3\null \nobreakspace\textup{{\textup  {(iv)}}\null }}), giving $g^*B\in\ProfOp_{n,\ell,p'}$ and $\partial_{\mathrm{mk}}(g^*B)=g^*\partial_{\mathrm{mk}}(B)$.
Every stratum of $\Ang(B)\in\PLStrat$ (\lk{lemma.13.12.2}{Lemma\nobreakspace 13.12.2\null }) is locally polyhedral (\lk{section*.1296}{Proposition\nobreakspace 11.2.31\null \nobreakspace\textup{{\textup  {(i)}}\null }}), so its preimage on each row $\Row_m^\ell\times\Delta^{p'}$ under the PL map $\id_{\partial D^n}\times g$ is locally polyhedral (\lk{lemma.11.1.24}{Lemma\nobreakspace 11.1.24\null }, \lk{definition.11.1.18}{Definition\nobreakspace 11.1.18\null }) and hence locally connected; thus every global piece of $g^*\Ang(B)$ is connected and locally connected, as is every stratum of $\Ang(g^*B)\in\PLStrat$ by \lk{lemma.13.12.2}{Lemma\nobreakspace 13.12.2\null } and \lk{section*.1296}{Proposition\nobreakspace 11.2.31\null \nobreakspace\textup{{\textup  {(i)}}\null }}.
Because $\delta$ remains a common collar width of $g^*B$ by \lk{section*.1537}{Lemma\nobreakspace 13.8.10\null \nobreakspace\textup{{\textup  {(i)}}\null }}, on each $U_J^\epsilon(\partial,\delta)\times\DSt{\ell}\times\Delta^{p'}$, \lk{section*.1621}{Lemma\nobreakspace 13.12.2\null \nobreakspace\textup{{\textup  {(ii)}}\null }} and \lk{lemma.13.3.3}{Lemma\nobreakspace 13.3.3\null }\lk{section*.1382}{\textup{{\textup  {(ii)}}\null }},\lk{section*.1384}{\textup{{\textup  {(iv)}}\null }} identify both $\Ang(g^*B)$ and $g^*\Ang(B)$ with $(g^*B_J^\epsilon)^\circ\times\partial([0,\delta)^J)$; hence $\Ang(g^*B)=g^*\Ang(B)$ by \lk{lemma.13.3.5}{Lemma\nobreakspace 13.3.5\null }.
Specializing to $g=\abs{\delta^0}\times\id_{\Delta^p}$ gives the final identity.

\emph{Assertion~\lk{section*.1626}{\textup{{\textup  {(iii)}}\null }}.}
Put $\epsilon_j=\operatorname{sgn}(\theta_j)$ for $j\in J$.
By \lk{section*.1621}{Lemma\nobreakspace 13.12.2\null \nobreakspace\textup{{\textup  {(ii)}}\null }}, the component of
\[
 L\cap\bigl(U_J^\epsilon(\partial,\delta)\times\DSt{k}\times\Delta^p\bigr)
\]
through $(\theta,t,q)$ is the image under $\kappa_J^\epsilon\times\id$ of $S_0\times\partial([0,\delta)^J)$, for a stratum $S_0$ of $(B_J^\epsilon)^\circ$ of relative spatial dimension $a_0$.
Since $B_J^\epsilon\in\Norm_{n-\abs{J},k}^{\geq r_J}(\Delta^p)$ with $r_J=n-\min J+1-\abs{J}$ (\lk{definition.13.8.14}{Definition\nobreakspace 13.8.14\null }, \lk{notation.13.6.5}{Notation\nobreakspace 13.6.5\null }, \lk{definition.13.8.7}{Definition\nobreakspace 13.8.7\null }), we have $r_J\leq a_0\leq n-\abs{J}$, so $a=a_0+\abs{J}-1$ satisfies $n-\min J\leq a\leq n-1$, giving $J\cup\{\min J,\ldots,n\}\subseteq\{n-a,\ldots,n\}$.
\end{proof}

\endgroup 
\begingroup 
\nn{}

\chapter{Arrays and free generation}\label{chap:arrgen-arrays}

The arrays $\ArrayR{n}_\bullet\colon\Delta^{\op}\to\Seg_n$ (\lk{definition.14.5.5}{Definition\nobreakspace 14.5.5\null }) are built as unital extensions of moving normal families on multisimplicial grids.
For $n\geq1$, the Array Theorem (\lk{theorem.14.5.11}{Theorem\nobreakspace 14.5.11\null }) identifies their top cells with pasting diagrams,
\[
  \Map\bigl(N_n c_n,\ArrayR{n}_k\bigr)\simeq\PastR{n}_k,
\]
their boundaries with $\partial\PastR{n}_k$, their restriction $\ArrayR{n}_\bullet(-,0)$ in the last spatial variable with $\ArrayR{n-1}_\bullet$, and unit precomposition with $-\times\R$.
The subarrays of dimension threshold $r$ are the arrays of dimension $n-r$ extended by $r$ spatial identities (\lk{proposition.14.5.14}{Proposition\nobreakspace 14.5.14\null }).
Geometric atoms are recognized by incidence: for a normal family $E\in\Norm_{n,0,0}$ and a node $Q$ of a transverse slicing tree, the restriction $E\|_Q$ is an intrinsic normal cone if and only if some interior vertex lies in the closure of every interior stratum, equivalently if there is a single interior vertex and every closed skeleton is connected (\lk{theorem.14.7.19}{Theorem\nobreakspace 14.7.19\null }).
Complete strong slicing partitions resolve normal families (\lk{corollary.14.8.34}{Corollary\nobreakspace 14.8.34\null }).
Their evaluations (\lk{lemma.14.9.11}{Lemma\nobreakspace 14.9.11\null }) give the moving-slicing resolutions of the multi-generator criterion (\lk{proposition.14.6.23}{Proposition\nobreakspace 14.6.23\null }).
Together they prove the Free Generation Theorem (\lk{theorem.14.9.14}{Theorem\nobreakspace 14.9.14\null }): for $n\geq1$ and $k\geq0$, the atomic boundary map $\partial_{\mathrm{atom}}$ induces an equivalence
\[
  N_n\bigl(\ArrayR{n-1}_k[\partial_{\mathrm{atom}}]\bigr)\xrightarrow{\;\simeq\;}\ArrayR{n}_k
\]
that identifies $\Gen_n(\ArrayR{n}_k)$ with the space of atomic families.
Initial-vertex-preserving directed operators induce inert functors (\lk{proposition.14.9.16}{Proposition\nobreakspace 14.9.16\null }).
All lower truncations and generators of $\ArrayR{n}_k$ are computed in \lk{corollary.14.9.17}{Corollary\nobreakspace 14.9.17\null }.

This chapter relies on \lk{section.A.3}{Section\nobreakspace A.3\null }, \lk{section.A.4}{Section\nobreakspace A.4\null }, \lk{section.A.5}{Section\nobreakspace A.5\null }, \lk{section.A.9}{Section\nobreakspace A.9\null }, and \lk{section.A.11}{Section\nobreakspace A.11\null } of the literature appendix.

\section{Open-validity resolutions}\label{sec:ehres-resolutions-limits}

This section relies on \lk{section.A.9}{Section\nobreakspace A.9\null } of the literature appendix.

\begin{definition}[Serre microfibrations]
\label{def:ehres-serre-microfibration}
A continuous map $p\colon E\to B$ is a \emph{Serre microfibration} if for every $m\geq0$ and every commuting square from $D^m\times\{0\}\to D^m\times[0,1]$ to $p$, there exist $\varepsilon\in(0,1]$ and a partial lift $D^m\times[0,\varepsilon]\to E$ extending the initial map at time $0$.
\end{definition}

\begin{definition}[Finite ordered simplicial complexes]
\label{def:ehres-ordered-complex}
A \emph{finite ordered simplicial complex} is a finite simplicial complex $L$ equipped with a partial order on its vertex set restricting to a total order on each simplex.
It is regarded as a simplicial set whose $p$-simplices are the weakly increasing tuples $v_0\leq\cdots\leq v_p$ of vertices spanning a simplex of $L$.
A \emph{finite ordered simplicial pair} $(L_0,L)$ consists of a finite ordered simplicial complex $L$ and a subcomplex $L_0\subseteq L$ with the restricted order.
\end{definition}

\begin{definition}[Squares deformable to a lift]
\label{def:ehres-deformable-lift}
Let $(L_0,L)$ be a finite ordered simplicial pair (\lk{definition.14.1.2}{Definition\nobreakspace 14.1.2\null }) and let $f\colon C\to A$ be a map of simplicial sets.
A commutative square from $L_0\to L$ to $f$ is \emph{deformable to a lift} if its geometric realization is homotopic, through commutative squares whose top map $\abs{L_0}\to\abs{C}$ may vary continuously, to a commutative square admitting a continuous diagonal lift:
\[
  \dg{149}{81.97972pt}{28.8197pt}{28.8197pt}
\]
\end{definition}

\begin{lemma}[Finite relative lifting tests with a moving boundary]
\label{lem:ehres-finite-relative-tests}
Let $f\colon C\to A$ be a map of simplicial sets.
If every commutative square from a finite ordered simplicial pair $(L_0,L)$ (\lk{definition.14.1.2}{Definition\nobreakspace 14.1.2\null }) to $f$ is deformable to a lift (\lk{definition.14.1.3}{Definition\nobreakspace 14.1.3\null }), then $f$ is a weak equivalence.
If $C$ and $A$ are Kan complexes, it suffices to test the pairs $(\partial\Delta^p,\Delta^p)$ for every $p\geq0$.
\end{lemma}
\begin{proof}[prf:ehres-finite-relative-tests]
The subdivision and moving-boundary deformation argument follows the polyhedral approximation method of Jardine (cf.\ \cite[{Lemma~5.1 and Theorem~5.2, pp.~53--57}]{Jar04} and \cite[{proof of Lemma~7.3, p.~64}]{Jar04}).

\emph{Step~1: if $C$ and $A$ are Kan complexes, the tests $(\partial\Delta^p,\Delta^p)$ make $f$ a weak equivalence.}
In a simplex-boundary test write $D=\abs{\Delta^p}$ and $B=\abs{\partial\Delta^p}$.
The endpoint lift together with the boundary homotopy gives a map $D\times\{1\}\cup B\times[0,1]\to\abs C$.
Composing with a strong deformation retraction of the prism $D\times[0,1]$ onto this union (\lk{proposition.A.11.17}{Proposition\nobreakspace A.11.17\null }) and restricting to $D\times\{0\}$ gives an extension of the original boundary map whose image in $\abs A$ is homotopic to the original disk relative to $B$.
Applying this test at $p=0$ to a vertex of $A$ produces a point of $\abs{C}$ (lying in the same path component of $\abs{C}$ as a vertex of $C$) whose image in $\abs{A}$ lies in the same path component as the given vertex, so $\pi_0(\abs{f})$ is surjective.
For injectivity, let $c_0,c_1$ be vertices of $C$ whose images are joined by a path $\gamma$ in $\abs{A}$. The one-skeleton gives a zigzag of edges joining the images.
Kan horn fillings reverse and compose these edges up to homotopy relative to their endpoints, giving an edge $a_0$ between the images.
Represent the loop $\gamma\cdot\abs{a_0}^{-1}$ at $f(c_0)$ by an edge with equal endpoints (\lk{proposition.A.9.12}{Proposition\nobreakspace A.9.12\null }).
A two-horn filler composes this edge with $a_0$, giving an edge $a$ whose realization is homotopic to $\gamma$ relative to the endpoints.
The test at $p=1$ applied to $a$ with boundary lift $(c_0,c_1)$ gives a continuous path in $\abs{C}$ and two endpoint homotopies.
Concatenating the first homotopy, this path and the reverse of the second homotopy joins $c_0$ to $c_1$ in $\abs{C}$.
Thus $\pi_0(\abs{f})$ is injective.

Fix a vertex $c$ of $C$ and $d\geq1$.
Every class in $\pi_d(\abs{A},f(c))$ is represented by a simplex $\Delta^d\to A$ with boundary constant at $f(c)$ (\lk{proposition.A.9.12}{Proposition\nobreakspace A.9.12\null }).
The test at $p=d$ applied to this simplex, with the boundary lift constant at $c$, gives a preimage in $\pi_d(\abs{C},c)$.
Hence $\pi_d(\abs{f},c)$ is surjective.
For injectivity, represent a class in its kernel by a simplex $\alpha\colon\Delta^d\to C$ with boundary constant at $c$.
There is a simplex $\omega\colon\Delta^{d+1}\to A$ with last face $f\alpha$ and all other faces constant at $f(c)$ (\lk{proposition.A.9.12}{Proposition\nobreakspace A.9.12\null }).
The test at $p=d+1$ applied to $\omega$, with boundary lift $\alpha$ on the last face and $c$ on the others, extends this lift to a map $\abs{\Delta^{d+1}}\to\abs{C}$.
All faces but the last are constant, so this map is a nullhomotopy of $\abs{\alpha}$ relative to its boundary.
Every path component of $\abs{C}$ contains a vertex, so $f$ is a weak equivalence.

\emph{Step~2: for general $f$, the hypothesis yields the simplex-boundary tests for $\Ex^\infty f$, up to comparing initial squares.}
By Step~1 applied to $\Ex^\infty f$ and \lk{proposition.A.9.13}{Proposition\nobreakspace A.9.13\null }, it suffices to verify the simplex-boundary tests for $\Ex^\infty f$.
A simplex-boundary square factors through $\Ex^r f$ for some finite $r$, and its adjoint is a square from $(\Sd^r\partial\Delta^p,\Sd^r\Delta^p)$ to $f$.
Apply the hypothesis to this finite pair and compose the resulting homotopy and endpoint lift with the canonical maps to $\Ex^\infty C$ and $\Ex^\infty A$ after realization.
It remains to join the initial square of this deformation to the given square through commutative squares.

\emph{Step~3: a face-compatible homotopy, by induction on $q$, joins the two squares.}
Write $b_q\colon\abs{\Sd^r\Delta^q}\xrightarrow{\cong}\abs{\Delta^q}$ for barycentric subdivision, $\eta^r_X\colon X\to\Ex^r X$ for the canonical map, and $u^r_K\colon K\to\Ex^r\Sd^r K$ for the adjunction unit of $\Sd^r\dashv\Ex^r$.
In $\abs{\Ex^r\Sd^r\Delta^q}$, compare $\abs{u^r_{\Delta^q}}$ with $\abs{\eta^r_{\Sd^r\Delta^q}}\circ b_q^{-1}$.
Both maps commute with face inclusions, and their target is weakly contractible since $\abs{\Sd^r\Delta^q}$ is a ball and $\eta^r$ is a weak equivalence (\lk{proposition.A.9.18}{Proposition\nobreakspace A.9.18\null }).
By induction on $q\geq0$, extend the homotopies already chosen on $\partial\abs{\Delta^q}\times[0,1]$, together with these two end maps, over $\abs{\Delta^q}\times[0,1]$.
Applying $\Ex^r$ of the adjoint simplex maps transports this face-compatible homotopy to the realized disk map into $\abs{\Ex^r A}$ and the boundary lift into $\abs{\Ex^r C}$, giving a homotopy through commutative squares in the realizations of $\Ex^r C\to\Ex^r A$.
After passage to $\Ex^\infty$ it joins the original square to the deformation supplied by the hypothesis, proving the required Kan test.
\end{proof}

\begin{definition}[Validity data]
\label{def:ehres-validity-data}
\emph{Validity data} $(W,\mathcal T,U)$ consist of the following.
\begin{enumerate}[label=\textup{(\arabic*)}]
  \item\ilb{item:ehres-validity-data-simplicial-object-affine-pullbacks} A simplicial set $W$ equipped with functorial pullbacks $a^*\colon W_p\to W_r$ along all affine maps $a\colon\abs{\Delta^r}\to\abs{\Delta^p}$ extending its simplicial operators.
  \item\ilb{item:ehres-validity-data-poset-choices} A poset $\mathcal T$.
  \item\ilb{item:ehres-validity-data-open-domains-affine-naturality} Open subsets $U_T(E)\subseteq\abs{\Delta^p}$, the \emph{validity domains}, for all $E\in W_p$ and $T\in\mathcal T$, satisfying $U_T(a^*E)=a^{-1}(U_T(E))$ for every affine map $a\colon\abs{\Delta^r}\to\abs{\Delta^p}$.
\end{enumerate}
For $E\in W_p$ and $x\in\abs{\Delta^p}$, the \emph{pointwise witness poset} is the full subposet $\mathcal T_x(E)=\{T\in\mathcal T:x\in U_T(E)\}$.
The \emph{bisimplicial set of valid witness chains} $A$ has as $(p,q)$-simplices the pairs $(E,T_0\leq\cdots\leq T_q)$ with $E\in W_p$ such that, for every $0\leq i\leq q$, $U_{T_i}(E)=\abs{\Delta^p}$.
\end{definition}

\begin{theorem}[Open-validity resolution on parameter simplices]
\label{thm:ehres-open-validity-resolution}
Let $(W,\mathcal T,U)$ be validity data (\lk{definition.14.1.5}{Definition\nobreakspace 14.1.5\null }) such that, for every $p\geq0$, every $E\in W_p$, and every $x\in\abs{\Delta^p}$, the realization $\abs{N\mathcal T_x(E)}$ is nonempty and weakly contractible.
Then the forgetful map $\diag A\to W$ is a weak equivalence.
\end{theorem}
\begin{proof}[prf:ehres-open-validity-resolution]
Let $Y_\bullet=N_{\mathrm{nd}}(\mathcal T)$ be the nondegenerate nerve of $\mathcal T$, whose $r$-simplices are the strictly increasing chains $C=(T_0<\cdots<T_r)$ in $\mathcal T$, so $\abs{Y_\bullet}\cong\abs{N\mathcal T}$ and every closed simplex embeds in $\abs{Y_\bullet}$.
For each $E\in W_p$, consider the degreewise open sub-semisimplicial space $X_\bullet(E)\subseteq Y_\bullet\times\abs{\Delta^p}$ with
\[
  X_r(E)=\coprod_{C\in Y_r}\{C\}\times\bigcap_{T\in C}U_T(E).
\]
By \lk{proposition.A.9.6}{Proposition\nobreakspace A.9.6\null } and \lk{proposition.A.9.7}{Proposition\nobreakspace A.9.7\null }, the projection $p_E\colon V_E=\abs{X_\bullet(E)}\to\abs{\Delta^p}$ is a Serre microfibration (\lk{definition.14.1.1}{Definition\nobreakspace 14.1.1\null }) whose fibre over each $x\in\abs{\Delta^p}$ is $\abs{N_{\mathrm{nd}}\mathcal T_x(E)}\cong\abs{N\mathcal T_x(E)}$, which is nonempty and weakly contractible.
By \lk{proposition.A.9.5}{Proposition\nobreakspace A.9.5\null }, $p_E$ is an acyclic Serre fibration.
By \lk{proposition.A.9.9}{Proposition\nobreakspace A.9.9\null } and \lk{proposition.A.9.10}{Proposition\nobreakspace A.9.10\null }, $\Sing(p_E)$ is a trivial Kan fibration, so every continuous boundary section $\partial\abs{\Delta^p}\to V_E$ extends to a continuous section $\abs{\Delta^p}\to V_E$ (including $p=0$).

\emph{Step~1: continuous witness sections.}
We verify \lk{lemma.14.1.4}{Lemma\nobreakspace 14.1.4\null } for a finite ordered simplicial pair $(L_0,L)$ (\lk{definition.14.1.2}{Definition\nobreakspace 14.1.2\null }) and a commutative square $(\alpha_0\colon L_0\to\diag A,\ \beta\colon L\to W)$.
For each nondegenerate $p$-simplex $\sigma$ of $L$, identify $\abs{\sigma}$ with $\abs{\Delta^p}$ by the vertex order, put $E_\sigma=\beta(\sigma)\in W_p$, and construct face-compatible sections $s_\sigma\colon\abs{\sigma}\to V_{E_\sigma}$.
For $\sigma\in L_0$ with $\alpha_0(\sigma)=(E_\sigma,T_0\leq\cdots\leq T_p)$, define $s_\sigma$ from the barycentric flag of $(T_0,\ldots,T_p)$, summing weights at repeated witnesses.
Extend inductively in $\dim\sigma$ over $\sigma\in L\setminus L_0$ by pasting face sections along $\partial\abs{\sigma}$ via $U_T(a^*E_\sigma)=a^{-1}(U_T(E_\sigma))$ and lifting across $p_{E_\sigma}$.

\emph{Step~2: valid witnesses on a subdivision.}
The flag components of $\{s_\sigma\}$ paste to a continuous map $g\colon\abs{L}\to\abs{N\mathcal T}$.
For each $T\in\mathcal T$, let $\mathcal O_T\subseteq\abs{L}$ be the open subset where the barycentric coordinate of $T$ in $g$ is positive.
Choose a finite subcover of $\abs{L}$ from the open sets $\mathcal O_T$.
Choose a finite subdivision $L'$ of $L$ whose closed vertex stars refine this subcover (\lk{proposition.A.11.6}{Proposition\nobreakspace A.11.6\null }), and for each vertex $v\in L'$ pick $\tau(v)$ with $\st(v,L')\subseteq\mathcal O_{\tau(v)}$.
On every simplex $\eta\in L'$ inside $\sigma\in L$, for every $x\in\abs{\eta}$ we have $\{\tau(v):v\in\eta\}\subseteq\supp(g(x))$, so $\{\tau(v):v\in\eta\}$ is totally ordered in $\mathcal T$ and valid throughout $\abs{\eta}$.

\emph{Step~3: the prism triangulation carries weakly increasing valid witnesses.}
Triangulate each prism $\abs{\sigma}\times[0,1]$ ($\sigma=[u_0<\cdots<u_p]\in L$), using only the bottom vertices of $\sigma$ and the top vertices of $L'|_{\abs{\sigma}}$, inductively in $p=\dim\sigma$, as the cone from its last bottom vertex $(u_p,0)$ onto $(L'|_{\abs{\sigma}})\times\{1\}$ and the opposite side prism $\abs{\partial_p\sigma}\times[0,1]$ (empty when $p=0$).
Because $u_p$ is also the last vertex of every face $\partial_i\sigma$ ($0\leq i<p$), these triangulations agree across all shared side prisms and restrict to $L\times\{0\}$ on the bottom and $L'\times\{1\}$ on the top.
By induction on $p$, every prism simplex $\xi$ in $\abs{\sigma}\times[0,1]$ is a join $(\eta\times\{1\})*(\rho\times\{0\})$ with $\eta\in L'|_{\abs{\sigma}}$ and $\rho\subseteq\sigma$ (either possibly empty) such that, whenever both are nonempty and $u_m=\min(\rho)$, $\abs{\eta}\subseteq\abs{[u_0,\ldots,u_m]}$.

Fix a linear extension $\leq_{\mathrm{lin}}$ of the finite subposet $\{\tau(v):v\in L'\}\subseteq\mathcal T$ and a total order $\preceq$ on the vertices of $L'$ such that $v\preceq w$ implies $\tau(v)\leq_{\mathrm{lin}}\tau(w)$.
For every $q$-simplex $\eta=[v_0\preceq\cdots\preceq v_q]$ of $L'$ contained in a simplex $\sigma\in L$, pulling $E_\sigma$ back along the affine map $\abs{\Delta^q}\to\abs{\sigma}$ sending $i\mapsto v_i$ and recording the chain $\tau(v_0)\leq\cdots\leq\tau(v_q)$ defines a simplicial lift $\alpha'\colon L'\to\diag A$.
Order the prism vertices by placing every top vertex $(v,1)$ ($v\in L'$) before every bottom vertex $(u,0)$ ($u\in L$), using $\preceq$ on $L'\times\{1\}$ and the given vertex order on $L\times\{0\}$.
Assign each bottom vertex $(u,0)$ over $L_0$ the $0$-simplex witness of $\alpha_0(u)$ and each top vertex $(v,1)$ the witness $\tau(v)$.
Fix $\sigma=[u_0<\cdots<u_p]\in L_0$ with $\alpha_0(\sigma)=(E_\sigma,T_0\leq\cdots\leq T_p)$, so that each bottom vertex $(u_i,0)$ ($0\leq i\leq p$) carries witness $T_i$.
Let $\xi=(\eta\times\{1\})*(\rho\times\{0\})$ be a prism simplex in $\abs{\sigma}\times[0,1]$, and set $m=p$ if $\rho=\varnothing$ and let $u_m=\min(\rho)$ otherwise.
Then, for every vertex $v\in\eta$, we have $v\in\abs{[u_0,\ldots,u_m]}$, so $\tau(v)\in\supp(g(v))\subseteq\{T_0,\ldots,T_m\}$.
Thus every witness on $\xi$ belongs to $\{T_0,\ldots,T_p\}$ and is valid on $\abs{\sigma}$.
Moreover, for every $v\in\eta$ and every $u_i\in\rho$, we have $\tau(v)\leq T_m\leq T_i$.
Since the witnesses on $\eta\times\{1\}$ and on $\rho\times\{0\}$ are already weakly increasing in $\mathcal T$, the witnesses along the ordered prism simplex $\xi$ are weakly increasing in $\mathcal T$.

\emph{Step~4: a homotopy of squares to the lifted square $\abs{\alpha'}$.}
Write $\beta'\colon L'\to W$ for the composite of $\alpha'$ with the forgetful map $\diag A\to W$.
For every simplex $\kappa\in L$ and every ordered prism simplex $\zeta$ in $\abs{\kappa}\times[0,1]$, pulling $E_\kappa$ back along $\abs{\zeta}\to\abs{\kappa}\times[0,1]\xrightarrow{\pr_1}\abs{\kappa}$ defines a base homotopy $H_W\colon\abs{L}\times[0,1]\to\abs{W}$ from $\abs{\beta}$ to $\abs{\beta'}$ and, together with the vertex witnesses over $L_0$, a boundary homotopy $H_A\colon\abs{L_0}\times[0,1]\to\abs{\diag A}$ from $\abs{\alpha_0}$ to the restriction of $\abs{\alpha'}$ to $\abs{L_0}\subseteq\abs{L}=\abs{L'}$.
Since $H_W$ and $H_A$ act through identical affine projection pullbacks, they form a homotopy of commutative squares to a square admitting the lift $\abs{\alpha'}$.
By \lk{lemma.14.1.4}{Lemma\nobreakspace 14.1.4\null }, $\diag A\to W$ is a weak equivalence.
\end{proof}

For comparison, the open-semisimplicial resolution of \lk{proposition.A.9.6}{Proposition\nobreakspace A.9.6\null } and the open hypercover theorem \cite[{Theorem~4.3 in the arXiv version}]{DI04} treat related local-to-global resolutions.

\section{Quasi-unital Segal objects}\label{sec:arrgen-formal}

For $n\geq1$, a non-unital $n$-uple category object whose quasi-units in each direction are quasi-unital in the remaining directions (\lk{section*.1636}{Definition\nobreakspace 14.2.5\null \nobreakspace\textup{{\textup  {(4)}}\null }}) extends essentially uniquely to a unital one (\lk{proposition.A.4.2}{Proposition\nobreakspace A.4.2\null }).
\lk{lemma.14.2.6}{Lemma\nobreakspace 14.2.6\null } and \lk{lemma.14.2.7}{Lemma\nobreakspace 14.2.7\null } make this usable on objects and morphisms.

\begin{notation}[Reserved letters and terminology of the chapter]
\label{not:arrgen-reserved-letters}
In the slicing constructions of this chapter, we reserve $P$ for slicing partitions, $Q$ for nodes and coordinate subrectangles, $D$ for ambient full-dimensional closed rectangles, $c$ for separator levels, $E$ and $F$ for normal and pasting families, $K$ for parameter polytopes, $\Gamma$ for finite simplicial complexes, and $r$ for dimension thresholds.
A \emph{separator} is a triple $(Q,i,c)$ (or its hyperplane piece $Q\cap\{x_i=c\}$), and a \emph{slicing partition} is a leaf set $P$.
Both can be \emph{transverse} or \emph{strong}, and a transverse slicing partition is \emph{complete} if every leaf restriction is vertex-free or an intrinsic normal cone (\lk{definition.14.8.1}{Definition\nobreakspace 14.8.1\null }).
A \emph{geometric atom} is a pasting diagram, and in positive dimension its normal model is an \emph{intrinsic normal cone} (\lk{theorem.14.7.19}{Theorem\nobreakspace 14.7.19\null }).
A family of geometric atoms has geometric atoms as fibres, and a directed family $E$ is atomic if $e_0^*E$ is such a family (\lk{definition.14.7.3}{Definition\nobreakspace 14.7.3\null }).
\end{notation}

\begin{convention}[Reduced $0$-fold Segal spaces]
\label{conv:arrgen-segal-degree-zero}
For $n=0$, put $\Seg_0=\Spa$.
\end{convention}

\begin{definition}[Segal equivalences]
\label{def:arrgen-segal-equivalences}
Let $n\geq1$.
A morphism $f$ in $\Fun((\Delta^{\op})^n,\Spa)$ is a \emph{Segal equivalence} if $\Map(f,X)$ is an equivalence for every Segal $n$-fold simplicial space $X$ (\lk{definition.1.1.13}{Definition\nobreakspace 1.1.13\null }), not necessarily reduced or complete.
\end{definition}

\begin{notation}[Injective multi-indices]
\label{not:arrgen-multi-indices}
For $n=0$, put $(\Delta_{\inj}^{\op})^0=\{()\}$.
For $n\geq1$ and $1\leq i\leq n$, write
\[
  (\Delta_{\inj}^{\op})^n_{\hat i}=(\Delta_{\inj}^{\op})^{\{1,\ldots,n\}\setminus\{i\}}
\]
for the product of the factors of $(\Delta_{\inj}^{\op})^n$ other than the $i$th.
For $a,b\geq0$, write $1^a0^b$ for the multi-index consisting of $a$ ones followed by $b$ zeros.
For $J\subseteq\{1,\ldots,n\}$, write $\mathbf1_J\in(\Delta_{\inj}^{\op})^n$ for the multi-index with $0$ on $J$ and $1$ on $\{1,\ldots,n\}\setminus J$.
For $n\geq0$, we call an element $r\in[n]^{\op}$ a \emph{threshold}, where $[n]^{\op}=\{0,\ldots,n\}$ has a unique arrow $r'\to r$ whenever $r\leq r'$.
\end{notation}

\begin{definition}[Quasi-units]
\label{def:arrgen-quasi-units}
Let $\cC$ be an $\infty$-category with finite limits, and write $j\colon\Delta_{\inj}\to\Delta$ for the wide subcategory of injective monotone maps.
Let $\Cat(\cC)\hookrightarrow\Fun(\Delta^{\op},\cC)$ and $\Cat_{\mathrm{nu}}(\cC)\hookrightarrow\Fun(\Delta_{\inj}^{\op},\cC)$ be the full subcategories of category objects (Segal objects) and of non-unital category objects.
\begin{enumerate}[label=\textup{(\arabic*)}]
  \item\ilb{item:arrgen-quasi-units-endpoint-compatible-composition}
    A \emph{quasi-unit} for $X\in\Cat_{\mathrm{nu}}(\cC)$ is a morphism $u\colon X_0\to X_1$ in $\cC$ equipped with an endpoint equivalence $(d_1,d_0)\circ u\simeq\Delta_{X_0}\colon X_0\to X_0\times X_0$ such that the two composites
    \begin{equations*}[rL]
      X_1 &\simeq X_0\mathop{\times}_{X_0}X_1\xrightarrow{\;u\times\id\;}X_1\mathop{\times}_{X_0}X_1\simeq X_2\xrightarrow{\;d_1\;}X_1, \\
      X_1 &\simeq X_1\mathop{\times}_{X_0}X_0\xrightarrow{\;\id\times u\;}X_1\mathop{\times}_{X_0}X_1\simeq X_2\xrightarrow{\;d_1\;}X_1
    \end{equations*}
    are homotopic to $\id_{X_1}$ over $X_0\times X_0$.
    We call $X$ \emph{quasi-unital} if it admits a quasi-unit.
  \item\ilb{item:arrgen-quasi-units-unital-morphisms}
    A morphism $\phi\colon X\to Y$ in $\Cat_{\mathrm{nu}}(\cC)$ between quasi-unital objects with quasi-units $u_X$ and $u_Y$ is \emph{quasi-unital} if there is a homotopy $\phi_1\circ u_X\simeq u_Y\circ\phi_0$ over $Y_0\times Y_0$, that is, a homotopy whose composite with $(d_1,d_0)$ is the homotopy induced by the endpoint equivalences of $u_X$ and $u_Y$ \cite[{Definition~4.7 and Definition~4.10}]{Hau21}.
  \item\ilb{item:arrgen-quasi-units-category-unital-objects}
    Write $\Cat_{\mathrm{qu}}(\cC)\subseteq\Cat_{\mathrm{nu}}(\cC)$ for the subcategory of quasi-unital objects and quasi-unital morphisms.
  \item\ilb{item:arrgen-quasi-units-iterated-objects}
    For $n\geq0$, define recursively $\Cat^0(\cC)=\Cat_{\mathrm{nu}}^0(\cC)=\Cat_{\mathrm{qu}}^0(\cC)=\cC$ and, for $n\geq1$,
    \begin{equations*}[rL]
      \Cat^n(\cC) &= \Cat\bigl(\Cat^{n-1}(\cC)\bigr)\hookrightarrow\Fun\bigl((\Delta^{\op})^n,\cC\bigr),\\
      \Cat_{\mathrm{nu}}^n(\cC) &= \Cat_{\mathrm{nu}}\bigl(\Cat_{\mathrm{nu}}^{n-1}(\cC)\bigr)\hookrightarrow\Fun\bigl((\Delta_{\inj}^{\op})^n,\cC\bigr).
    \end{equations*}
    Let $\Cat_{\mathrm{qu}}^n(\cC)\subseteq\Cat_{\mathrm{nu}}^n(\cC)$ be the subcategory defined recursively by $\Cat_{\mathrm{qu}}^n(\cC)=\Cat_{\mathrm{qu}}(\Cat_{\mathrm{qu}}^{n-1}(\cC))$, consisting of non-unital $n$-uple category objects that are quasi-unital in each direction with each directional quasi-unit quasi-unital in the remaining $n-1$ directions, and directionwise quasi-unital morphisms.
    Let $\Seg^n(\cC)\subseteq\Cat^n(\cC)$, $\Seg_{\mathrm{nu}}^n(\cC)\subseteq\Cat_{\mathrm{nu}}^n(\cC)$, and $\Seg_{\mathrm{qu}}^n(\cC)\subseteq\Cat_{\mathrm{qu}}^n(\cC)$ be the full subcategories of \emph{reduced} objects, defined recursively for $n\geq1$ by constancy of $X_{0,\bullet,\ldots,\bullet}$ in the last $n-1$ variables and reduction of $X_{m_1,\bullet,\ldots,\bullet}$ for every $m_1\geq0$ (with $\Seg^0(\cC)=\cC$).
    For $\cC=\Spa$, write $\Seg_n=\Seg^n(\Spa)$ for the $\infty$-category of reduced $n$-fold Segal spaces (\lk{definition.1.1.13}{Definition\nobreakspace 1.1.13\null }, \lk{convention.14.2.2}{Convention\nobreakspace 14.2.2\null }).
\end{enumerate}
\end{definition}

\begin{lemma}[Quasi-units are unique and invariant under equivalence]
\label{lem:arrgen-quasi-unit-uniqueness}
Let $\cC$ be an $\infty$-category with finite limits.
\begin{enumerate}[label=\textup{(\roman*)}]
  \item\ilb{item:arrgen-quasi-unit-uniqueness-units}
    Every two quasi-units $u,u'\colon X_0\to X_1$ for $X\in\Cat_{\mathrm{nu}}(\cC)$ are homotopic as morphisms $(X_0,\Delta_{X_0})\to(X_1,(d_1,d_0))$ in $\cC_{/(X_0\times X_0)}$, endowed with their endpoint equivalences $(d_1,d_0)\circ u\simeq\Delta_{X_0}\simeq(d_1,d_0)\circ u'$ (\lk{section*.1633}{Definition\nobreakspace 14.2.5\null \nobreakspace\textup{{\textup  {(1)}}\null }}).
  \item\ilb{item:arrgen-quasi-unit-uniqueness-units-preserved-equivalences}
    For every equivalence $\phi\colon X\xrightarrow{\simeq}Y$ in $\Cat_{\mathrm{nu}}(\cC)$, if $X$ admits a quasi-unit $u_X$ then $Y$ admits the quasi-unit $\phi_1\circ u_X\circ\phi_0^{-1}$, and if both $X$ and $Y$ are quasi-unital then $\phi$ is quasi-unital.
  \item\ilb{item:arrgen-quasi-unit-uniqueness-repleteness}
    For every $n\geq1$, the subcategories $\Cat_{\mathrm{qu}}(\cC)\subseteq\Cat_{\mathrm{nu}}(\cC)$, $\Cat_{\mathrm{qu}}^n(\cC)\subseteq\Cat_{\mathrm{nu}}^n(\cC)$, and $\Seg_{\mathrm{qu}}^n(\cC)\subseteq\Seg_{\mathrm{nu}}^n(\cC)$ are replete.
\end{enumerate}
\end{lemma}
\begin{proof}[prf:arrgen-quasi-unit-uniqueness]
\emph{Assertion~\lk{section*.1637}{\textup{{\textup  {(i)}}\null }}.}
This is \lk{proposition.A.4.3}{Proposition\nobreakspace A.4.3\null }.

\emph{Assertion~\lk{section*.1638}{\textup{{\textup  {(ii)}}\null }}.}
Let $\phi\colon X\xrightarrow{\simeq}Y$ be an equivalence in $\Cat_{\mathrm{nu}}(\cC)$, and assume $X$ admits a quasi-unit $u_X$.
Set $v=\phi_1\circ u_X\circ\phi_0^{-1}\colon Y_0\to Y_1$.
Naturality of $\phi$ at $d_1,d_0\colon[0]\to[1]$ provides an endpoint equivalence $(d_1,d_0)\circ v\simeq\Delta_{Y_0}$.
Naturality of $\phi$ at the face maps of $[2]$, together with the Segal equivalences of $X$ and $Y$, identifies left and right composition with $v$ in $Y_2\simeq Y_1\times_{Y_0}Y_1$ with the conjugates by $\phi_1$ of left and right composition with $u_X$ in $X_2\simeq X_1\times_{X_0}X_1$.
Both conjugates are homotopic to $\id_{Y_1}$ over $Y_0\times Y_0$, so $v$ is a quasi-unit for $Y$.
For every quasi-unit $u_Y$ of $Y$, \lk{section*.1637}{\textup{{\textup  {(i)}}\null }} yields an equivalence $v\simeq u_Y$ in $\cC_{/(Y_0\times Y_0)}$, giving $\phi_1\circ u_X\simeq u_Y\circ\phi_0$ over $Y_0\times Y_0$; hence $\phi$ is quasi-unital (\lk{section*.1634}{Definition\nobreakspace 14.2.5\null \nobreakspace\textup{{\textup  {(2)}}\null }}).

\emph{Assertion~\lk{section*.1639}{\textup{{\textup  {(iii)}}\null }}.}
We show by induction on $n\geq1$ that if $\phi\colon X\xrightarrow{\simeq}Y$ is an equivalence in $\Cat_{\mathrm{nu}}^n(\cC)$ and $X\in\Cat_{\mathrm{qu}}^n(\cC)$, then $Y\in\Cat_{\mathrm{qu}}^n(\cC)$ and $\phi$ is an equivalence in $\Cat_{\mathrm{qu}}^n(\cC)$.
For $n=1$, \lk{section*.1638}{\textup{{\textup  {(ii)}}\null }} places $Y\in\Cat_{\mathrm{qu}}(\cC)$ and shows that both $\phi$ and $\phi^{-1}$ lie in $\Cat_{\mathrm{qu}}(\cC)$.
For $n\geq2$, assume the claim holds for $n-1$.
For every $[m_1]\in\Delta_{\inj}^{\op}$, the slice $\phi_{m_1,\bullet}\colon X_{m_1,\bullet}\xrightarrow{\simeq}Y_{m_1,\bullet}$ is an equivalence in $\Cat_{\mathrm{nu}}^{n-1}(\cC)$ with $X_{m_1,\bullet}\in\Cat_{\mathrm{qu}}^{n-1}(\cC)$, so by the induction hypothesis $Y_{m_1,\bullet}\in\Cat_{\mathrm{qu}}^{n-1}(\cC)$ and $\phi_{m_1,\bullet}$ is an equivalence in $\Cat_{\mathrm{qu}}^{n-1}(\cC)$.
Since $\Cat_{\mathrm{qu}}^{n-1}(\cC)\subseteq\Cat_{\mathrm{nu}}^{n-1}(\cC)$ is a subcategory, $\phi$ is an equivalence in $\Cat_{\mathrm{nu}}(\Cat_{\mathrm{qu}}^{n-1}(\cC))$.
By \lk{section*.3097}{Proposition\nobreakspace A.4.2\null \nobreakspace\textup{{\textup  {(ii)}}\null }}, $\Cat_{\mathrm{qu}}^{n-1}(\cC)\simeq\Cat^{n-1}(\cC)$ has finite limits computed pointwise in $\cC$.
Applying the base case $n=1$ inside $\Cat_{\mathrm{qu}}^{n-1}(\cC)$ yields $Y\in\Cat_{\mathrm{qu}}(\Cat_{\mathrm{qu}}^{n-1}(\cC))=\Cat_{\mathrm{qu}}^n(\cC)$ and shows that $\phi$ is an equivalence in $\Cat_{\mathrm{qu}}^n(\cC)$.
Because $\Seg_{\mathrm{qu}}^n(\cC)\subseteq\Cat_{\mathrm{qu}}^n(\cC)$ is a full subcategory closed under equivalences (\lk{section*.1636}{Definition\nobreakspace 14.2.5\null \nobreakspace\textup{{\textup  {(4)}}\null }}), $\Seg_{\mathrm{qu}}^n(\cC)\subseteq\Seg_{\mathrm{nu}}^n(\cC)$ is also replete.
\end{proof}

\begin{lemma}[Quasi-unitality of morphisms is detected directionwise]
\label{lem:arrgen-quasi-unital-directionwise}
Let $\cC$ be an $\infty$-category with finite limits and let $n\geq1$.
\begin{enumerate}[label=\textup{(\roman*)}]
  \item\ilb{item:arrgen-quasi-unital-directionwise-limits}
    The functors
    \begin{equations*}[rL]
      \Cat_{\mathrm{qu}}^n(\cC)&\longrightarrow\Cat_{\mathrm{nu}}^n(\cC)\hookrightarrow\Fun\bigl((\Delta_{\inj}^{\op})^n,\cC\bigr),\\
      \Seg_{\mathrm{qu}}^n(\cC)&\longrightarrow\Seg_{\mathrm{nu}}^n(\cC)\hookrightarrow\Fun\bigl((\Delta_{\inj}^{\op})^n,\cC\bigr)
    \end{equations*}
    are subcategory inclusions preserving finite limits.
    In particular, their mapping spaces are unions of path components of those in $\Fun((\Delta_{\inj}^{\op})^n,\cC)$.
  \item\ilb{item:arrgen-quasi-unit-uniqueness-directionwise-detection}
    A morphism $\phi\colon X\to Y$ in $\Fun((\Delta_{\inj}^{\op})^n,\cC)$ between objects of $\Cat_{\mathrm{qu}}^n(\cC)$ (respectively $\Seg_{\mathrm{qu}}^n(\cC)$) lies in $\Cat_{\mathrm{qu}}^n(\cC)$ (respectively $\Seg_{\mathrm{qu}}^n(\cC)$) if and only if, for every $1\leq i\leq n$, $\phi$ is quasi-unital in direction $i$ as a morphism in $\Cat_{\mathrm{nu}}(\Fun((\Delta_{\inj}^{\op})^n_{\hat i},\cC))$ (\lk{notation.14.2.4}{Notation\nobreakspace 14.2.4\null }).
\end{enumerate}
\end{lemma}
\begin{proof}[prf:arrgen-quasi-unital-directionwise]
\emph{Assertion~\lk{section*.1641}{\textup{{\textup  {(i)}}\null }}.}
Let $I$ be $\Delta$ or $\Delta_{\inj}$.
Finite limits in $\Fun((I^{\op})^n,\cC)$ are pointwise.

\emph{Step~1: category objects and reduced objects are closed under finite limits in $\Fun((I^{\op})^n,\cC)$.}
The Segal maps in one variable, at fixed values of the others, compare $X_m$ with an iterated pullback of copies of $X_1$ over $X_0$.
Pointwise finite limits commute with these pullbacks, so they preserve the Segal conditions in every variable.

For every $b\geq0$, a functor $F\colon(I^{\op})^b\to\cC$ is equivalent to a constant one if and only if it sends every arrow to an equivalence.
To see this, let $T\colon I\to I$ adjoin a greatest element to every ordinal.
The inclusions of the old ordinal and of the new element give natural transformations
\[
  \id_{(I^{\op})^b}\longleftarrow(T^{\op})^b\longrightarrow\const_{([0],\ldots,[0])},
\]
which $F$ sends to equivalences if it sends every arrow to an equivalence.
This condition on arrows is preserved by pointwise finite limits.
Hence reduced objects, which are defined by constancy of slices (\lk{section*.1636}{Definition\nobreakspace 14.2.5\null \nobreakspace\textup{{\textup  {(4)}}\null }}), are closed under finite limits.

\emph{Step~2: the quasi-unital subcategories.}
Restriction along $(j^{\op})^n$ preserves pointwise limits and induces equivalences $\Cat^n(\cC)\xrightarrow{\simeq}\Cat_{\mathrm{qu}}^n(\cC)$ and $\Seg^n(\cC)\xrightarrow{\simeq}\Seg_{\mathrm{qu}}^n(\cC)$ (\lk{section*.3097}{Proposition\nobreakspace A.4.2\null \nobreakspace\textup{{\textup  {(ii)}}\null }}, \lk{section*.3098}{Proposition\nobreakspace A.4.2\null \nobreakspace\textup{{\textup  {(iii)}}\null }}).
By Step~1 for $I=\Delta$, finite limits in $\Cat_{\mathrm{qu}}^n(\cC)$ and $\Seg_{\mathrm{qu}}^n(\cC)$ are therefore pointwise, and by Step~1 for $I=\Delta_{\inj}$ they are also limits in $\Cat_{\mathrm{nu}}^n(\cC)$ and $\Seg_{\mathrm{nu}}^n(\cC)$.
Quasi-unital objects and morphisms form subcategories (\lk{section*.1635}{Definition\nobreakspace 14.2.5\null \nobreakspace\textup{{\textup  {(3)}}\null }}, \lk{section*.1636}{Definition\nobreakspace 14.2.5\null \nobreakspace\textup{{\textup  {(4)}}\null }}).
Since subcategory inclusions are $(-1)$-truncated on mapping spaces, their mapping spaces are unions of path components of those in $\Fun((\Delta_{\inj}^{\op})^n,\cC)$.

\emph{Assertion~\lk{section*.1642}{\textup{{\textup  {(ii)}}\null }}.}
Every morphism $\phi\colon X\to Y$ in $\Cat_{\mathrm{qu}}^n(\cC)$ extends to $\Cat^n(\cC)$ (\lk{section*.3097}{Proposition\nobreakspace A.4.2\null \nobreakspace\textup{{\textup  {(ii)}}\null }}).
For $1\leq i\leq n$, restricting the extension in all variables except the $i$th gives a morphism in $\Cat(\Fun((\Delta_{\inj}^{\op})^n_{\hat i},\cC))$.
Hence $\phi$ is quasi-unital in direction $i$ (\lk{section*.3096}{Proposition\nobreakspace A.4.2\null \nobreakspace\textup{{\textup  {(i)}}\null }}, \lk{section*.1638}{Lemma\nobreakspace 14.2.6\null \nobreakspace\textup{{\textup  {(ii)}}\null }}).

Conversely, assume that $\phi\colon X\to Y$ is quasi-unital in every direction $1\leq i\leq n$.
We show by induction on $n\geq1$ that $\phi$ lies in $\Cat_{\mathrm{qu}}^n(\cC)$.
For $n=1$, this holds by \lk{section*.1635}{Definition\nobreakspace 14.2.5\null \nobreakspace\textup{{\textup  {(3)}}\null }}.
For $n\geq2$, put
\[
  \cB=\Cat_{\mathrm{qu}}^{n-1}(\cC),
  \qquad
  \cD=\Fun\bigl((\Delta_{\inj}^{\op})^{n-1},\cC\bigr).
\]
By~\lk{section*.1641}{\textup{{\textup  {(i)}}\null }}, $\cB\to\cD$ is a subcategory inclusion preserving finite limits.
For each $[m_1]\in\Delta_{\inj}^{\op}$ and each $2\leq i\leq n$, evaluation at $[m_1]$ preserves finite limits, so $\phi_{m_1,-}$ is quasi-unital in direction $i-1$.
By the induction hypothesis, $\phi_{m_1,-}$ lies in $\cB$ for every $[m_1]$, so $\phi$ lies in $\Cat_{\mathrm{nu}}(\cB)$.

It remains to show that $\phi$ is quasi-unital in direction $1$ as a morphism in $\Cat_{\mathrm{nu}}(\cB)$.
Write subscripts for the first variable, and let $u_X$ and $u_Y$ be direction-$1$ quasi-units of $X$ and $Y$ in $\cB$.
They are also quasi-units in $\cD$, because $\cB\to\cD$ preserves finite limits.
Since $\phi$ is quasi-unital in direction $1$ in $\Cat_{\mathrm{nu}}(\cD)$, there are quasi-units $u'_X$ and $u'_Y$ in $\cD$ with $\phi_1\circ u'_X\simeq u'_Y\circ\phi_0$ over $Y_0\times Y_0$ (\lk{section*.1634}{Definition\nobreakspace 14.2.5\null \nobreakspace\textup{{\textup  {(2)}}\null }}).
By \lk{section*.1637}{Lemma\nobreakspace 14.2.6\null \nobreakspace\textup{{\textup  {(i)}}\null }}, there are homotopies over $Y_0\times Y_0$
\[
  \phi_1\circ u_X\simeq\phi_1\circ u'_X\simeq u'_Y\circ\phi_0\simeq u_Y\circ\phi_0.
\]
Their concatenation is a path between two points of $\Map_{\cB_{/(Y_0\times Y_0)}}(X_0,Y_1)$ in the space $\Map_{\cD_{/(Y_0\times Y_0)}}(X_0,Y_1)$, where $X_0$ lies over $Y_0\times Y_0$ by $\Delta_{Y_0}\circ\phi_0$ and $Y_1$ by $(d_1,d_0)$.
These spaces are the fibres of $\Map(X_0,Y_1)\to\Map(X_0,Y_0\times Y_0)$ in $\cB$ and in $\cD$, so the map from the first to the second is a monomorphism by~\lk{section*.1641}{\textup{{\textup  {(i)}}\null }}.
Hence the path lifts to $\cB$, and $\phi$ lies in $\Cat_{\mathrm{qu}}(\cB)=\Cat_{\mathrm{qu}}^n(\cC)$.
The case of $\Seg_{\mathrm{qu}}^n(\cC)$ follows because $\Seg_{\mathrm{qu}}^n(\cC)\subseteq\Cat_{\mathrm{qu}}^n(\cC)$ is full (\lk{section*.1636}{Definition\nobreakspace 14.2.5\null \nobreakspace\textup{{\textup  {(4)}}\null }}).
\end{proof}

\section{Normal families on rectangles}\label{sec:arrgen-normal-rectangles}

Before constructing moving normal arrays, we establish the basic PL operations on normal families over rectangles: sheet-matching extensions (\lk{lemma.14.3.2}{Lemma\nobreakspace 14.3.2\null }), coordinate transport, slab insertion, and facet gluing (\lk{lemma.14.3.6}{Lemma\nobreakspace 14.3.6\null }), the minimum-deformation homotopy (\lk{lemma.14.3.9}{Lemma\nobreakspace 14.3.9\null }, \lk{theorem.14.3.10}{Theorem\nobreakspace 14.3.10\null }), and Reedy fibrancy of normal grid limits (\lk{lemma.14.3.14}{Lemma\nobreakspace 14.3.14\null }).

\begin{definition}[Sheet-matching homeomorphisms]
\label{def:arrgen-sheet-matching}
Let $K$ be a locally finite polyhedron (\lk{definition.11.1.6}{Definition\nobreakspace 11.1.6\null }), let $m\geq1$, and let $a_0,\ldots,a_m\colon K\to\R$ and $b_0,\ldots,b_m\colon K\to\R$ be PL functions such that, for every $p\in K$ and all $0\leq i,j\leq m$,
\[
  \operatorname{sgn}\bigl(a_i(p)-a_j(p)\bigr)=\operatorname{sgn}\bigl(b_i(p)-b_j(p)\bigr),
  \qquad
  a_0(p)\leq a_i(p)\leq a_m(p),
  \qquad
  a_0(p)<a_m(p).
\]
Set
\begin{equations*}[rL]
  X_a&=\bigl\{(x,p)\in\R\times K:a_0(p)\leq x\leq a_m(p)\bigr\},\\
  X_b&=\bigl\{(y,p)\in\R\times K:b_0(p)\leq y\leq b_m(p)\bigr\}.
\end{equations*}
For a closed subpolyhedron $M\subseteq K$ (\lk{definition.11.1.6}{Definition\nobreakspace 11.1.6\null }), a \emph{sheet-matching homeomorphism over $M$} is a PL homeomorphism $H\colon X_a|_M\xrightarrow{\cong}X_b|_M$ over $M$, of the form $H(x,p)=(\psi(x,p),p)$, that is strictly increasing in $x$ on every fibre and satisfies $\psi(a_i(p),p)=b_i(p)$ for every $0\leq i\leq m$ and every $p\in M$.
Write $\operatorname{Match}_{a,b}(M)\in\sSet$ for the simplicial set whose $k$-simplices are the sheet-matching homeomorphisms $X_a|_{M}\times\Delta^k\xrightarrow{\cong}X_b|_{M}\times\Delta^k$ over $M\times\Delta^k$ (for the pulled-back sheets $a_i\circ\pr_M$ and $b_i\circ\pr_M$), with simplicial operators given by pullback along $\id\times\abs{\beta}$.
\end{definition}

\begin{lemma}[Sheet-matching homeomorphisms extend uniquely up to contractible choice]
\label{lem:arrgen-relative-interval-transport}
Let $K$ be a locally finite polyhedron, let $M\subseteq K$ be a closed subpolyhedron, let $a_0,\ldots,a_m$ and $b_0,\ldots,b_m$ be PL sheet functions as in \lk{definition.14.3.1}{Definition\nobreakspace 14.3.1\null }, and let $H_M\in\operatorname{Match}_{a,b}(M)_0$ be a sheet-matching homeomorphism over $M$.
\begin{enumerate}[label=\textup{(\roman*)}]
  \item\ilb{item:arrgen-relative-interval-transport-extension}
    There exists a sheet-matching homeomorphism $H\in\operatorname{Match}_{a,b}(K)_0$ over $K$ with $H|_{X_a|_M}=H_M$.
  \item\ilb{item:arrgen-relative-interval-transport-kan-space}
    The fibre of the restriction map $\operatorname{Match}_{a,b}(K)\to\operatorname{Match}_{a,b}(M)$ over $H_M$ is a contractible Kan complex.
\end{enumerate}
\end{lemma}
\begin{proof}[prf:arrgen-relative-interval-transport]
By the pointwise sign equality, for every $p\in K$ and every $0\leq i\leq m$, we have $b_0(p)\leq b_i(p)\leq b_m(p)$ and $b_0(p)<b_m(p)$.
The sets $X_a$ and $X_b$ are closed subpolyhedra of $\R\times K$ (\lk{lemma.11.1.24}{Lemma\nobreakspace 11.1.24\null }).

\emph{Assertion~\lk{section*.1644}{\textup{{\textup  {(i)}}\null }}.}

\emph{Step~1: a triangulation $T$ of $K$ on whose open simplices every $a_i-a_j$ has constant sign.}
Choose a locally finite triangulation of $K$ in which $M$ is a subcomplex and every $a_i$ and $b_i$ is affine on every simplex (\lk{definition.11.1.6}{Definition\nobreakspace 11.1.6\null }, \lk{section*.1240}{Lemma\nobreakspace 11.1.13\null \nobreakspace\textup{{\textup  {(i)}}\null }}).
Cut each simplex by the zero hyperplanes of those affine differences $a_i-a_j$ ($0\leq i<j\leq m$) that do not vanish identically on it.
The cuts agree on shared faces, and the resulting locally finite complex of compact convex polytopes subdivides without new vertices (\lk{proposition.A.11.5}{Proposition\nobreakspace A.11.5\null }, \lk{proposition.A.11.13}{Proposition\nobreakspace A.11.13\null }).
This yields a locally finite triangulation $T$ of $K$ in which $M$ is a subcomplex, every $a_i$ and $b_i$ is simplexwise affine, and every difference $a_i-a_j$, and hence also $b_i-b_j$, has constant sign on each open simplex $\sigma^\circ$ of $T$.

\emph{Step~2: extension over one simplex $\sigma\notin M$.}
For every simplex $\sigma\in T$ contained in $M$, set $H_\sigma=H_M|_{X_a|_\sigma}$.
We extend inductively over the simplices $\sigma\in T$ not contained in $M$, in increasing order of $\dim\sigma\geq0$, to sheet-matching homeomorphisms $H_\sigma\colon X_a|_\sigma\xrightarrow{\cong}X_b|_\sigma$ over $\sigma$ restricting to $H_\tau$ over every proper face $\tau\subsetneq\sigma$.
Fix such a $\sigma$, and let $H_{\partial\sigma}$ be the glued sheet-matching homeomorphism over $\partial\sigma$ (empty when $\dim\sigma=0$).
Because $a_i-a_j$ and $b_i-b_j$ share constant signs on $\sigma^\circ$, the equality classes of $\{0,\ldots,m\}$ on $\sigma^\circ$ agree for the two families; pick representatives $0=\lambda_0,\lambda_1,\ldots,\lambda_s=m$ ($s\geq1$) with $a_{\lambda_0}<\cdots<a_{\lambda_s}$ and $b_{\lambda_0}<\cdots<b_{\lambda_s}$ on $\sigma^\circ$.
By continuity, the weak inequalities and class equalities hold on all of $\sigma$.
For each $1\leq\ell\leq s$, form the compact convex $(\dim\sigma+1)$-polytopes
\begin{equations*}[rL]
  C_\ell^\sigma&=\bigl\{(x,p)\in\R\times\sigma:a_{\lambda_{\ell-1}}(p)\leq x\leq a_{\lambda_\ell}(p)\bigr\},\\
  D_\ell^\sigma&=\bigl\{(y,p)\in\R\times\sigma:b_{\lambda_{\ell-1}}(p)\leq y\leq b_{\lambda_\ell}(p)\bigr\}.
\end{equations*}
The relative boundary $\partial C_\ell^\sigma$ is the union of the graphs of $a_{\lambda_{\ell-1}}|_\sigma$ and $a_{\lambda_\ell}|_\sigma$ and $C_\ell^\sigma\cap(\R\times\partial\sigma)$.
Prescribe $(a_{\lambda_j}(p),p)\mapsto(b_{\lambda_j}(p),p)$ on the two graphs ($j\in\{\ell-1,\ell\}$) and $H_{\partial\sigma}$ over $\partial\sigma$.
These assignments agree on all overlaps, including boundary points where $a_{\lambda_{\ell-1}}(p)=a_{\lambda_\ell}(p)$ because $b_{\lambda_{\ell-1}}(p)=b_{\lambda_\ell}(p)$ there, so they define a PL homeomorphism $\theta_\ell\colon\partial C_\ell^\sigma\xrightarrow{\cong}\partial D_\ell^\sigma$ over $\sigma$ (\lk{proposition.A.11.2}{Proposition\nobreakspace A.11.2\null }).

Let $p_\sigma\in\sigma^\circ$ be the barycentre of $\sigma$, and let $c_\ell\in\operatorname{int}(C_\ell^\sigma)$ and $d_\ell\in\operatorname{int}(D_\ell^\sigma)$ be the midpoints of their nondegenerate vertical fibres over $p_\sigma$.
The polytopes $C_\ell^\sigma$ and $D_\ell^\sigma$ are the cones over their relative boundaries with apices $c_\ell$ and $d_\ell$, so coning $\theta_\ell$ gives a PL homeomorphism $\widehat\theta_\ell\colon C_\ell^\sigma\xrightarrow{\cong}D_\ell^\sigma$ with $\widehat\theta_\ell(c_\ell)=d_\ell$ (\lk{proposition.A.11.3}{Proposition\nobreakspace A.11.3\null }).
Because $\pr_\sigma$ is affine, sends both $c_\ell$ and $d_\ell$ to $p_\sigma$, and is preserved by $\theta_\ell$, the map $\widehat\theta_\ell$ commutes with $\pr_\sigma$.
On each interval fibre over $p\in\sigma^\circ$, $\widehat\theta_\ell$ is a continuous bijection sending the lower endpoint to the lower endpoint, hence strictly increasing.
Adjacent polytopes $C_\ell^\sigma$ and $C_{\ell+1}^\sigma$ meet along the graph of $a_{\lambda_\ell}|_\sigma$ where $\widehat\theta_\ell$ and $\widehat\theta_{\ell+1}$ agree, and nonadjacent ones meet only over $\partial\sigma$, so the $\widehat\theta_\ell$ glue to a sheet-matching homeomorphism $H_\sigma\colon X_a|_\sigma\xrightarrow{\cong}X_b|_\sigma$ (\lk{proposition.A.11.2}{Proposition\nobreakspace A.11.2\null }).

\emph{Step~3: gluing over $T$.}
The compact closed subpolyhedra $\{X_a|_\sigma\}_{\sigma\in T}$ and $\{X_b|_\sigma\}_{\sigma\in T}$ form locally finite covers of $X_a$ and $X_b$.
Hence the $H_\sigma$ and $H_\sigma^{-1}$ glue to a sheet-matching PL homeomorphism $H\colon X_a\xrightarrow{\cong}X_b$ extending $H_M$ (\lk{proposition.A.11.2}{Proposition\nobreakspace A.11.2\null }, \lk{lemma.11.1.5}{Lemma\nobreakspace 11.1.5\null }, \lk{section*.1240}{Lemma\nobreakspace 11.1.13\null \nobreakspace\textup{{\textup  {(i)}}\null }}).

\emph{Assertion~\lk{section*.1645}{\textup{{\textup  {(ii)}}\null }}.}
For every $k\geq0$, a map from $\partial\Delta^k$ into the fibre over $H_M$ prescribes compatible sheet-matching homeomorphisms over $K\times\partial_j\Delta^k$ ($0\leq j\leq k$) agreeing with $H_M\times\id_{\Delta^k}$ over $M\times\partial_j\Delta^k$.
Together with $H_M\times\id_{\Delta^k}$ over $M\times\Delta^k$, these glue on the closed subpolyhedron $M'=(K\times\partial\Delta^k)\cup(M\times\Delta^k)$ of the locally finite polyhedron $K\times\Delta^k$ to a sheet-matching homeomorphism over $M'$ (\lk{proposition.A.11.2}{Proposition\nobreakspace A.11.2\null }, \lk{section*.1240}{Lemma\nobreakspace 11.1.13\null \nobreakspace\textup{{\textup  {(i)}}\null }}, \lk{definition.11.1.22}{Definition\nobreakspace 11.1.22\null }).
Applying~\lk{section*.1644}{\textup{{\textup  {(i)}}\null }} to $(K\times\Delta^k,M')$ fills $\partial\Delta^k\to\Delta^k$ for every $k\geq0$, so the fibre is a contractible Kan complex by \lk{proposition.A.9.10}{Proposition\nobreakspace A.9.10\null }.
\end{proof}

\begin{convention}[Rectangles and face thresholds]
\label{conv:arrgen-rectangles}
Let $n\geq1$.
\begin{enumerate}[label=\textup{(\arabic*)}]
  \item\ilb{item:arrgen-rectangles-affine-identification-coordinate}
    A full-dimensional closed coordinate rectangle $D=\prod_{i=1}^n[a_i,b_i]\subset\R^n$ ($a_i<b_i$) is identified with $D^n=[-1,1]^n$ by the ordered affine isomorphism
    \[
      D\xrightarrow{\;\cong\;}D^n,
      \qquad
      x\longmapsto\biggl(\frac{2x_i-a_i-b_i}{b_i-a_i}\biggr)_{i=1}^n.
    \]
    A normal family $F\in\Norm^{\geq r}_{n,k}(K)$ on $D$ is one on $D^n$ (\lk{definition.13.8.7}{Definition\nobreakspace 13.8.7\null }) under this identification.
  \item\ilb{item:arrgen-rectangles-face-thresholds}
    For $0\leq r\leq n$ and $J\subseteq\{1,\ldots,n\}$, we use the face thresholds $r_J$ of \lk{notation.13.6.5}{Notation\nobreakspace 13.6.5\null } (for the ambient dimension $n$), extended to $J=\varnothing$ by setting $r_\varnothing=r$.
\end{enumerate}
\end{convention}

\begin{notation}[Face-refined restriction]
\label{not:arrgen-face-restriction}
Let $n\geq1$, $k\geq0$, let $K$ be a parameter polytope, and let $E$ be a partition of $U\times\DSt{k}\times K$ for a subset $U\subseteq\R^n$.
For a closed coordinate subrectangle $Q\subseteq U$ (with its free coordinates taken in increasing order), write $E\|_Q$ for the partition of $Q\times\DSt{k}\times K$ obtained by restricting $E$ to $Q\times\DSt{k}\times K$, intersecting with the open coordinate faces of $Q$, and taking connected components on each directed row $\Row_j^k\times K$.
More generally, for a subset $B'\subseteq\DSt{k}\times K$, write $E\|_{Q\times B'}$ for the restriction of $E$ to $Q\times B'$ refined by the open coordinate faces of $Q$ into connected components on each row $(Q\times B')\cap(\R^n\times\Row_j^k\times K)$.
When $Q(p)=\prod_{i=1}^n[u_i(p),v_i(p)]\subseteq U$ is a moving coordinate rectangle over $K$ with PL endpoints $u_i\leq v_i$ on $K$, write $E\|_Q$ for the partition of $\{(x,t,p):x\in Q(p)\}$ obtained by restricting $E$, refining by which of the equations $x_i=u_i(p)$ and $x_i=v_i(p)$ ($1\leq i\leq n$) hold, and taking rowwise connected components.
In particular, for PL functions $c<d$ in coordinate $i$, write $E\|_{[c,d]_i}$ for the restriction to $\{c\leq x_i\leq d\}$ refined by $\{x_i=c\}$ and $\{x_i=d\}$ into rowwise connected components.
The same rule defines $E\|_Q$ and $E\|_{[c,d]_i}$ when $E$ is a partition of a moving carrier $\{(x,t,p):x\in D(p)\}$ and $Q(p)\subseteq D(p)$.
\end{notation}

\begin{construction}[Slab insertion and facet gluing]
\label{con:arrgen-normal-operations}
Let $n\geq1$, $k\geq0$, $0\leq r\leq n$, and let $K$ be a parameter polytope (\lk{definition.11.2.39}{Definition\nobreakspace 11.2.39\null }).
\begin{enumerate}[label=\textup{(\arabic*)}]
  \item\ilb{item:arrgen-normal-operations-inflation}
    For $i\in\{1,\ldots,n\}$ and $F\in\Norm^{\geq r_{\{i\}}}_{n-1,k}(K)$ on $D^{n-1}$ (\lk{convention.14.3.3}{Convention\nobreakspace 14.3.3\null }), define the \emph{normal product slab} $\operatorname{Infl}_i(F)$ on $D^n\times\DSt{k}\times K$ by inserting $[-1,1]_{\mathrm{st}}$ in coordinate $i$ (placing the $n-1$ coordinates of $F$ in $\{1,\ldots,n\}\setminus\{i\}$ in order).
    For $m,t\geq0$, define the $t$-fold last-coordinate insertion starting in spatial dimension $m$ by
    \[
      \operatorname{Infl}^t=\operatorname{Infl}_{m+t}\circ\cdots\circ\operatorname{Infl}_{m+1},
      \qquad
      \operatorname{Infl}^0=\id.
    \]
  \item\ilb{item:arrgen-normal-operations-gluing}
    Let $D=\prod_{j=1}^n[a_j,b_j]\subset\R^n$ be a full-dimensional closed rectangle, fix $i\in\{1,\ldots,n\}$ and $a_i<c<b_i$, and put $D^-=D\cap\{x_i\leq c\}$ and $D^+=D\cap\{x_i\geq c\}$.
    Let $E^\pm\in\Norm^{\geq r}_{n,k}(K)$ on $D^\pm$ have collar widths $\delta_\pm$ and a common collar profile $F_0$ along $x_i=c$, and put
    \[
      \eta=\tfrac12\min\bigl\{(c-a_i)\delta_-,\,(b_i-c)\delta_+\bigr\}.
    \]
    The \emph{normal facet gluing} $E^-\cup_i E^+$ is the partition of $D\times\DSt{k}\times K$ into the classes of the equivalence relation generated by lying in one stratum of $E^-$ or $E^+$, or in one set $S\times(c-\eta,c+\eta)_i$ with $S\in F_0$.
\end{enumerate}
\end{construction}

\begin{lemma}[Normal families are preserved by coordinate transport, slab insertion, and facet gluing]
\label{lem:arrgen-normal-transport-slabs}
Let $n\geq1$, $k\geq0$, $0\leq r\leq n$, let $K$ be a parameter polytope, and let $D=\prod_{i=1}^n[a_i,b_i]$ and $D'=\prod_{i=1}^n[a'_i,b'_i]$ be full-dimensional closed rectangles (\lk{convention.14.3.3}{Convention\nobreakspace 14.3.3\null }).
\begin{enumerate}[label=\textup{(\roman*)}]
  \item\ilb{item:arrgen-normal-transport-slabs-coordinate}
    Let $h\colon D\times K\xrightarrow{\cong}D'\times K$, $h(x,p)=(h_1(x_1,p),\ldots,h_n(x_n,p),p)$, be a jointly PL homeomorphism over $K$ strictly increasing in each $x_i$, and set $H(x,t,p)=(h_1(x_1,p),\ldots,h_n(x_n,p),t,p)$.
    The map $F\mapsto H^*F$ is a bijection from $\Norm^{\geq r}_{n,k}(K)$ on $D'$ to $\Norm^{\geq r}_{n,k}(K)$ on $D$, and its collar profiles satisfy $(H^*F)_J^\epsilon=H_{\notin J}^*(F_J^\epsilon)$ for every $(J,\epsilon)\in\cF_n$, where $H_{\notin J}$ omits the coordinates in $J$.
  \item\ilb{item:arrgen-normal-transport-slabs-product}
    For every $i\in\{1,\ldots,n\}$ and every $F\in\Norm^{\geq r_{\{i\}}}_{n-1,k}(K)$, the normal product slab of \lk{section*.1649}{Construction\nobreakspace 14.3.5\null \nobreakspace\textup{{\textup  {(1)}}\null }} satisfies $\operatorname{Infl}_i(F)\in\Norm^{\geq r}_{n,k}(K)$ on $D^n$, with collar profiles $(\operatorname{Infl}_i F)_{\{i\}}^\pm=F$ and $(\operatorname{Infl}_i F)_{\{j\}}^\pm=\operatorname{Infl}_{i'}(F_{\{j'\}}^\pm)$ for $j\neq i$, where $i'$ is the position of $i$ after deletion of $j$ and $j'$ is the position of $j$ after deletion of $i$.
    At $i=n$, $\operatorname{Infl}_n(F)=F\times[-1,1]_{\mathrm{st}}$ satisfies $\operatorname{int}(\operatorname{Infl}_n F)=(\operatorname{int}F)\times\R$ (\lk{proposition.13.8.17}{Proposition\nobreakspace 13.8.17\null }).
    More generally, for $m,t\geq0$, $0\leq v\leq m$, $E\in\Norm^{\geq v}_{m,k}(K)$, and $(J,\epsilon)\in\cF_{m+t}$, putting $A=J\cap\{1,\ldots,m\}$ and $B=J\setminus A$, we have $\operatorname{Infl}^t(E)\in\Norm^{\geq v+t}_{m+t,k}(K)$ and
    \[
      \partial_J^\epsilon\bigl(\operatorname{Infl}^t E\bigr)
      =\operatorname{Infl}^{t-\abs{B}}\bigl(\partial_A^{\epsilon|_A}E\bigr),
    \]
    with $\partial_\varnothing=\id$, $\operatorname{Infl}^0=\id$, and surviving coordinates in their original order.
  \item\ilb{item:arrgen-normal-transport-slabs-facet-gluing}
    In \lk{section*.1650}{Construction\nobreakspace 14.3.5\null \nobreakspace\textup{{\textup  {(2)}}\null }}, the gluing $G=E^-\cup_i E^+$ lies in $\Norm^{\geq r}_{n,k}(K)$ on $D$, has collar width $2\eta/(b_i-a_i)$, and does not depend on the chosen collar widths $\delta_\pm$.
    It restricts to $E^-$ on $\{x_i<c\}$, to $E^+$ on $\{x_i>c\}$, and to $F_0\times(c-\eta,c+\eta)_i$ on $\{\abs{x_i-c}<\eta\}$.
    For every $(J,\epsilon)\in\cF_n$, its collar profile is
    \[
      G_J^\epsilon=
      \begin{cases}
        (E^{\epsilon_i})_J^\epsilon & \text{if }i\in J,\\
        (E^-)_J^\epsilon\cup_{i'}(E^+)_J^\epsilon & \text{if }i\notin J,
      \end{cases}
    \]
    where $i'$ is the position of $i$ after deletion of $J$ (\lk{section*.1505}{Notation\nobreakspace 13.6.1\null \nobreakspace\textup{{\textup  {(3)}}\null }}).
\end{enumerate}
\end{lemma}
\begin{proof}[prf:arrgen-normal-transport-slabs]
Put $Y=\DSt{k}\times K$.
A substratification of $D\times Y$ is normal of threshold $r$ if its spatial interior is flagged-stratified of threshold $r$ and it admits uniform facet collars (\lk{definition.13.8.7}{Definition\nobreakspace 13.8.7\null }).
Its collar profiles are then normal at their face thresholds (\lk{section*.1542}{Proposition\nobreakspace 13.8.13\null \nobreakspace\textup{{\textup  {(ii)}}\null }}).

\emph{Assertion~\lk{section*.1651}{\textup{{\textup  {(i)}}\null }}.}
By \lk{section*.1647}{Convention\nobreakspace 14.3.3\null \nobreakspace\textup{{\textup  {(1)}}\null }}, we may assume $D=D'=D^n$.
Let $F\in\Norm^{\geq r}_{n,k}(K)$ on $D^n$ have collar width $\delta'\in(0,1)$.
Each $h_j(-,p)$ is an increasing homeomorphism of $[-1,1]$, so $H$ preserves the open faces of $D^n$ and the rows of $Y$.
Hence $H^*F$ is a substratification of $D^n\times Y$ (\lk{section*.1383}{Lemma\nobreakspace 13.3.3\null \nobreakspace\textup{{\textup  {(iii)}}\null }}).
For $1\leq d\leq n$, the restriction of $H$ to the spatial interior covers, under $\last_d\times\id_Y$, the PL homeomorphism
\[
  (x_{>n-d},t,p)\longmapsto\bigl((h_j(x_j,p))_{j>n-d},t,p\bigr).
\]
Thus \lk{proposition.13.5.3}{Proposition\nobreakspace 13.5.3\null } proves that $(H^*F)^\circ$ is flagged-stratified with identical relative spatial dimensions and threshold $r$.
By compactness of $K$, choose $\delta\in(0,1)$ such that, for every $1\leq j\leq n$,
\begin{equations*}[rL]
  h_j\bigl([-1,-1+\delta)\times K\bigr)&\subseteq[-1,-1+\delta'),\\
  h_j\bigl((1-\delta,1]\times K\bigr)&\subseteq(1-\delta',1].
\end{equations*}
For $(J,\epsilon)\in\cF_n$ and $j\in J$, $H$ sends points of $W_J^\epsilon(\delta)\times Y$ with inward distance $w_j=1-\epsilon_jx_j$ to points with inward distance in $[0,\delta')$, which vanishes if and only if $w_j=0$.
On $W_J^\epsilon(\delta')\times Y$, the family $F$ is the product of $F_J^\epsilon$ with $[0,\delta')_{\mathrm{st}}^J$ (\lk{lemma.13.8.8}{Lemma\nobreakspace 13.8.8\null }).
Hence
\[
  (\kappa_J^\epsilon\times\id_Y)^*(H^*F)
  =H_{\notin J}^*(F_J^\epsilon)\times[0,\delta)_{\mathrm{st}}^J.
\]
Restriction to $w=0$ gives the profile formula, and the sets $J=\{j\}$ give uniform facet collars of width $\delta$.
Thus $H^*F\in\Norm^{\geq r}_{n,k}(K)$, and the same argument for $H^{-1}$ proves bijectivity.

\emph{Assertion~\lk{section*.1652}{\textup{{\textup  {(ii)}}\null }}.}
The product $\operatorname{Infl}_i(F)$ refines the open faces of $D^n$ and the rows of $Y$ and belongs to $\PLStrat$ (\lk{proposition.11.4.3}{Proposition\nobreakspace 11.4.3\null }, \lk{lemma.11.4.8}{Lemma\nobreakspace 11.4.8\null }).
Let $S$ be a stratum of $F^\circ$ of relative spatial dimension $d_0\geq r_{\{i\}}$.
Then $S\times(-1,1)_i$ has relative spatial dimension $d_0+1\geq\max\{r,n-i+1\}\geq r$, and the last $d_0+1$ coordinates consist of $i$ together with the last $d_0$ coordinates outside $\{i\}$ (\lk{section*.1510}{Lemma\nobreakspace 13.6.6\null \nobreakspace\textup{{\textup  {(iii)}}\null }}).
Hence the products of row charts of $F^\circ$ with $\id_{(-1,1)_i}$ are row charts of the spatial interior of $\operatorname{Infl}_i(F)$ (\lk{definition.13.2.16}{Definition\nobreakspace 13.2.16\null }), which is therefore flagged-stratified of threshold $r$ (\lk{corollary.13.4.44}{Corollary\nobreakspace 13.4.44\null }).

Let $\delta\in(0,1)$ be a collar width of $F$ (arbitrary if $n=1$), and let $(J,\epsilon)\in\cF_n$.
In the subscripts of $F$, we keep the names in $\{1,\ldots,n\}\setminus\{i\}$ of its coordinates.
On the collar $W_J^\epsilon(\delta)\times Y$, the collar insertion acts on $F$ in the coordinates $J\setminus\{i\}$, and it pulls the inserted interval back to $[0,\delta)_{\mathrm{st}}$ if $i\in J$.
By \lk{lemma.13.8.8}{Lemma\nobreakspace 13.8.8\null } and \lk{section*.1382}{Lemma\nobreakspace 13.3.3\null \nobreakspace\textup{{\textup  {(ii)}}\null }}, $\operatorname{Infl}_i(F)$ is there the product of $[0,\delta)_{\mathrm{st}}^J$ with
\[
  (\operatorname{Infl}_i F)_J^\epsilon=
  \begin{cases}
    F_{J\setminus\{i\}}^{\epsilon|_{J\setminus\{i\}}} & \text{if }i\in J,\\
    \operatorname{Infl}_{i'}(F_J^\epsilon) & \text{if }i\notin J,
  \end{cases}
\]
where $F_\varnothing=F$ and $i'$ is the position of $i$ after deletion of $J$.
Thus $\operatorname{Infl}_i(F)\in\Norm^{\geq r}_{n,k}(K)$ with the stated profiles.
The identification $\operatorname{int}(\operatorname{Infl}_n F)=(\operatorname{int}F)\times\R$ is \lk{proposition.13.8.17}{Proposition\nobreakspace 13.8.17\null }.

Applying the single insertion for $s=1,\ldots,t$ places $\operatorname{Infl}^t(E)$ in $\Norm^{\geq v+t}_{m+t,k}(K)$.
In the product $\operatorname{Infl}^t(E)=E\times([-1,1]_{\mathrm{st}})^t$, the face insertion at $(J,\epsilon)$ restricts $E$ along $(A,\epsilon|_A)$, fixes the factors in $B$ at their endpoints, and leaves the other $t-\abs{B}$ factors free in their original order.
By \lk{section*.1382}{Lemma\nobreakspace 13.3.3\null \nobreakspace\textup{{\textup  {(ii)}}\null }}, this gives $\partial_J^\epsilon(\operatorname{Infl}^t E)=\operatorname{Infl}^{t-\abs{B}}(\partial_A^{\epsilon|_A}E)$.

\emph{Assertion~\lk{section*.1653}{\textup{{\textup  {(iii)}}\null }}.}
Put $I=(c-\eta,c+\eta)$.
By \lk{section*.1647}{Convention\nobreakspace 14.3.3\null \nobreakspace\textup{{\textup  {(1)}}\null }}, the collars of $E^-$ and $E^+$ along $x_i=c$ have extents $\tfrac12(c-a_i)\delta_-\geq\eta$ and $\tfrac12(b_i-c)\delta_+\geq\eta$ in the coordinate $x_i$.

\emph{Step~1: $G$ is a substratification with the stated restrictions.}
Cover $D\times Y$ by the relatively open sets
\[
  U_-=\{x_i<c\},\qquad U_+=\{x_i>c\},\qquad U_0=\{x_i\in I\},
\]
equipped with the partitions $E^-|_{U_-}$, $E^+|_{U_+}$ and $F_0\times I_i$.
The first two belong to $\PLStrat$ (\lk{lemma.11.2.36}{Lemma\nobreakspace 11.2.36\null }).
The third is an open restriction of a product slab on $F_0\in\Norm^{\geq r_{\{i\}}}_{n-1,k}(K)$, which is normal by~\lk{section*.1652}{\textup{{\textup  {(ii)}}\null }} and~\lk{section*.1651}{\textup{{\textup  {(i)}}\null }}, so it belongs to $\PLStrat$ as well.
On $U_\pm\cap U_0$, the collars of $E^\pm$ identify $E^\pm$ with the product of $F_0$ and an open interval.
Hence the three partitions agree on overlaps, and \lk{lemma.13.3.6}{Lemma\nobreakspace 13.3.6\null } glues them to an object of $\PLStrat$.
Its strata are the classes of the relation generated by lying in one stratum of $E^-|_{U_-}$, of $E^+|_{U_+}$ or of $F_0\times I_i$.
The strata of $E^\pm$ outside $U_\pm$ are the strata of $F_0$ at $x_i=c$, so this relation is the one defining $G$.
Shrinking $\eta$ does not change it, because each half of $S\times I_i$ lies in one stratum of $E^-$ or $E^+$.
Every stratum of $G$ lies in one open face of $D$ and in one row, because $[c-\eta,c+\eta]\subset(a_i,b_i)$.

\emph{Step~2: the spatial interior of $G$ is flagged-stratified of threshold $r$.}
This holds for the restrictions of $G$ to the spatial interiors of $U_-$, $U_+$ and $U_0$, which are restrictions of spatial interiors of normal families of threshold $r$.
A stratum of such a restriction is open in a stratum of $G$ and has the same dimension (\lk{section*.1296}{Proposition\nobreakspace 11.2.31\null \nobreakspace\textup{{\textup  {(i)}}\null }}).
Hence row charts and relative spatial dimensions of $G^\circ$ can be computed on this cover, and the claim follows from \lk{corollary.13.4.44}{Corollary\nobreakspace 13.4.44\null }.

\emph{Step~3: collars and profiles.}
Put $\delta=2\eta/(b_i-a_i)$, and let $(J,\epsilon)\in\cF_n$.
Since $c-a_i<b_i-a_i$ and $b_i-c<b_i-a_i$, we have $\delta<\min\{\delta_-,\delta_+\}$.

If $i\in J$, the collar $W_J^\epsilon(\delta)$ of $D$ has extent $\eta$ in coordinate $i$, so it lies in $U_{\epsilon_i}$ and inside the corresponding collar of $E^{\epsilon_i}$.
The two inward distances in coordinate $i$ differ by a positive factor and have the same zero set.
Hence $G$ restricts on this collar to $(E^{\epsilon_i})_J^\epsilon\times[0,\delta)_{\mathrm{st}}^J$ (\lk{lemma.13.8.8}{Lemma\nobreakspace 13.8.8\null }).

If $i\notin J$, the profiles $(E^\pm)_J^\epsilon$ are normal, have collar widths $\delta_\pm$, and have the common profile $(F_0)_J^\epsilon$ along $x_i=c$, with the coordinates of $F_0$ named as above (\lk{section*.1542}{Proposition\nobreakspace 13.8.13\null \nobreakspace\textup{{\textup  {(ii)}}\null }}, \lk{lemma.13.8.8}{Lemma\nobreakspace 13.8.8\null }).
Step~1 applies to their gluing $G'=(E^-)_J^\epsilon\cup_{i'}(E^+)_J^\epsilon$.
The partitions $(\kappa_J^\epsilon\times\id_Y)^*G$ and $G'\times[0,\delta)_{\mathrm{st}}^J$ both restrict to
\[
  (E^\pm)_J^\epsilon\times[0,\delta)_{\mathrm{st}}^J\ \text{ on }\{\pm(x_i-c)>0\},
  \qquad
  (F_0)_J^\epsilon\times I_i\times[0,\delta)_{\mathrm{st}}^J\ \text{ on }\{x_i\in I\}
\]
by the simultaneous collars of $E^\pm$ and $F_0$.
Their pieces are connected and locally connected, so they coincide (\lk{lemma.13.3.5}{Lemma\nobreakspace 13.3.5\null }).

In both cases, restriction to $w=0$ gives the stated profile, and the sets $J=\{j\}$ give uniform facet collars of width $\delta$.
\end{proof}

\begin{construction}[Unmarked continuation]
\label{con:arrgen-unmarked-continuation}
Let $n\geq1$, $k\geq0$, $0\leq r\leq n$, let $K$ be a parameter polytope, and let $E\in\Norm^{\geq r}_{n,k}(K)$ have collar width $\delta\in(0,1)$ (\lk{definition.13.8.7}{Definition\nobreakspace 13.8.7\null }).
The \emph{unmarked continuation} is the partition $E^{\mathrm{unm}}=(\beta_\delta^n\times\id_{\DSt{k}\times K})^*E^\circ$ of $(-1-\delta,1+\delta)^n\times\DSt{k}\times K$, where $\beta_\delta$ is the collar stretch of \lk{construction.13.8.12}{Construction\nobreakspace 13.8.12\null } restricted to $(-1-\delta,1+\delta)$.
For a normal family on a full-dimensional closed rectangle $D=\prod_{i=1}^n[a_i,b_i]$, $E^{\mathrm{unm}}$ is transported along the ordered affine identification of \lk{convention.14.3.3}{Convention\nobreakspace 14.3.3\null }.
\end{construction}

\begin{construction}[Minimum deformation]
\label{con:arrgen-minimum-deformation}
Let $n\geq1$, $k\geq0$, $1\leq d\leq n$, let $K$ be a parameter polytope, and let $E\in\Norm^{\geq d}_{n,k}(K)$ on $D^n=D^{n-1}\times D^1_z$, where $D^1_z=[-1,1]$.
\begin{enumerate}[label=\textup{(\arabic*)}]
  \item\ilb{item:arrgen-minimum-deformation-continuation-last-coordinate-collars}
    Choose a collar width $\delta\in(0,1)$ of $E$ with unmarked continuation $E^{\mathrm{unm}}$ (\lk{construction.14.3.7}{Construction\nobreakspace 14.3.7\null }).
    The \emph{continuation} $E_{\mathrm{cont}}$ is the partition of $D^{n-1}\times D^1_z\times\DSt{k}\times K$ obtained by restricting $E^{\mathrm{unm}}$ to $D^{n-1}\times[-1,1]_z\times\DSt{k}\times K$, intersecting with the open coordinate faces of $D^{n-1}$ (keeping $\{x_i=\pm1\}$ for $1\leq i<n$, without marking $\{z=\pm1\}$), and taking connected components on each row $\Row_j^k\times K$.
  \item\ilb{item:arrgen-minimum-deformation-upper-slice}
    Set $w_s(z)=\min\{z,s\}$ on $D^1_z\times[-1,1]_s$.
    The \emph{minimum deformation} $\operatorname{MinDef}(E)$ is the partition of $D^n\times\DSt{k}\times K\times[-1,1]_s$ obtained by pulling $E_{\mathrm{cont}}$ back along $(x',z,t,p,s)\mapsto(x',w_s(z),t,p)$, refining by the faces $\{z=\pm1\}$, and taking connected components on each row $\Row_j^k\times K\times[-1,1]_s$.
    For every $s\in[-1,1]$, write $\operatorname{MinDef}_s(E)$ for the restriction of $\operatorname{MinDef}(E)$ to the parameter slice at $s$.
\end{enumerate}
\end{construction}

\begin{lemma}[The minimum deformation is a normal homotopy]
\label{lem:arrgen-minimum-deformation}
Let $n\geq1$, $k\geq0$, $1\leq d\leq n$, let $K$ be a parameter polytope, and let $E\in\Norm^{\geq d}_{n,k}(K)$, with $E_{\mathrm{cont}}$ and $\operatorname{MinDef}(E)$ as in \lk{construction.14.3.8}{Construction\nobreakspace 14.3.8\null }.
\begin{enumerate}[label=\textup{(\roman*)}]
  \item\ilb{item:arrgen-minimum-deformation-normality}
    The partitions $E_{\mathrm{cont}}$ and $\operatorname{MinDef}(E)$ do not depend on the choice of collar width $\delta$ in \lk{construction.14.3.8}{Construction\nobreakspace 14.3.8\null }, and
    \[
      \operatorname{MinDef}(E)\in\Norm^{\geq d}_{n,k}\bigl(K\times[-1,1]_s\bigr),
      \qquad
      E_{\mathrm{cont}}|_{z=s}\in\Norm^{\geq d-1}_{n-1,k}\bigl(K\times[-1,1]_s\bigr).
    \]
  \item\ilb{item:arrgen-minimum-deformation-endpoints}
    We have $\operatorname{MinDef}_1(E)=E$ and $\operatorname{MinDef}_{-1}(E)=\operatorname{Infl}_n(\partial_{\{n\}}^- E)$.
    Let $K_0\subseteq K$ be a closed subpolyhedron, and let $F$ be a partition of $D^{n-1}\times\DSt{k}\times K_0$ with $E|_{K_0}=F\times[-1,1]_{\mathrm{st}}$.
    Then
    \[
      \operatorname{MinDef}(E)|_{K_0\times[-1,1]_s}=F\times[-1,1]_{\mathrm{st}}\times[-1,1]_s,
    \]
    where $[-1,1]_s$ is a single piece.
    In particular, $\operatorname{MinDef}_s(E)|_{K_0}=F\times[-1,1]_{\mathrm{st}}$ for every $s\in[-1,1]$.
  \item\ilb{item:arrgen-minimum-deformation-naturality}
    For every directed operator $\alpha\colon[\ell]\to[k]$ and every PL map $f\colon K'\to K$ of parameter polytopes,
    \begin{equations*}[rL]
      \operatorname{MinDef}(\alpha^*E)&=\alpha^*\operatorname{MinDef}(E),\\
      \operatorname{MinDef}(f^*E)&=(f\times\id_{[-1,1]_s})^*\operatorname{MinDef}(E).
    \end{equations*}
    For every nonempty $J\subseteq\{1,\ldots,n-1\}$ and every $\epsilon\in\{-,+\}^J$, we have $\partial_J^\epsilon\operatorname{MinDef}(E)=\operatorname{MinDef}(\partial_J^\epsilon E)$.
\end{enumerate}
\end{lemma}
\begin{proof}[prf:arrgen-minimum-deformation]
We show that $E_{\mathrm{cont}}$ is independent of $\delta$ and that $\operatorname{MinDef}(E)=\widehat{\mathcal F}$ for a pasting family $\mathcal F\in\Past^{\geq d}(\FlagR{n}\times\DSt{k}\times K\times[-1,1]_s)$ with end radius $\varrho^{-1}(1-\delta/2)$.
Put $Y=\DSt{k}\times K$ and $Y'=Y\times[-1,1]_s$, let $\delta\in(0,1)$ be a collar width of $E$ (\lk{definition.13.8.7}{Definition\nobreakspace 13.8.7\null }), and let $E^{\mathrm{unm}}=(\beta_\delta^n\times\id_Y)^*E^\circ$ be its unmarked continuation on $(-1-\delta,1+\delta)^n\times Y$ (\lk{construction.14.3.7}{Construction\nobreakspace 14.3.7\null }).

\emph{Step~1: $E_{\mathrm{cont}}$ is independent of $\delta$ and forgets only $\{z=\pm1\}$.}
The family $(\beta_\delta^n\times\id_Y)^*E^\circ$ on $\R^n\times Y$ is flagged-stratified of dimension threshold $d$ (\lk{proposition.13.5.3}{Proposition\nobreakspace 13.5.3\null }, \lk{section*.1477}{Lemma\nobreakspace 13.5.4\null \nobreakspace\textup{{\textup  {(ii)}}\null }}).
Hence its restriction $E^{\mathrm{unm}}$ is a coordinate-flag row germ of dimension threshold $d\geq1$ (\lk{section*.1467}{Lemma\nobreakspace 13.4.45\null \nobreakspace\textup{{\textup  {(ii)}}\null }}).
For every $1\leq j\leq n$ and $\epsilon\in\{-,+\}$, it is independent of $x_j$ on $\{\epsilon x_j>1-\delta\}\times Y$.
If $\delta'\in(0,\delta]$ is a second collar width of $E$, then for every $x\in D^n$ and every $1\leq j\leq n$, either $\abs{x_j}\leq1-\delta$ (where $\beta_\delta(x_j)=x_j=\beta_{\delta'}(x_j)$) or $\epsilon x_j>1-\delta$ (where both $\beta_\delta(x_j)$ and $\beta_{\delta'}(x_j)$ lie in $\{\epsilon y_j>1-\delta\}$, on which $E^\circ$ is independent of $y_j$).
Hence $E^{\mathrm{unm}}|_{D^n\times Y}$ does not depend on $\delta$, and neither do $E_{\mathrm{cont}}$ nor $\operatorname{MinDef}(E)$.

We claim that $E_{\mathrm{cont}}$ is the component pullback of $E$ along
\[
  D^{n-1}\times[-1,1]_z\times Y\longrightarrow D^{n-1}\times(-1,1)_z\times Y,
  \qquad
  (x',z,y)\longmapsto\bigl(x',\beta_\delta(z),y\bigr).
\]
Both partitions refine the open faces of $D^{n-1}$, so we may compare them on the open face with fixed coordinates $L\subseteq\{1,\ldots,n-1\}$ and signs $\mu$.
There $E_{\mathrm{cont}}$ is the component pullback of $E^\circ$ along $(x',z,y)\mapsto(\beta_\delta^{n-1}(x'),\beta_\delta(z),y)$.
The coordinates in $L$ have the constant inward distance $1-\beta_\delta(1)\in(0,\delta)$, at which the simultaneous collars of $E$ restrict to the same partition $E_L^\mu$ as at distance zero (\lk{lemma.13.8.8}{Lemma\nobreakspace 13.8.8\null }).
For $i\notin L$, the points $\beta_\delta(x_i)$ and $x_i$ agree or lie in one open collar, so replacing the first by the second keeps every point in its stratum.
This proves the claim (\lk{section*.1381}{Lemma\nobreakspace 13.3.3\null \nobreakspace\textup{{\textup  {(i)}}\null }}).

In the same way, $\beta_\delta(z)$ may be replaced by $z$ when $\abs{z}<1$, and $\beta_\delta(z)$ lies in the open collar of $\{z=\pm1\}$ when $\pm z>1-\delta$.
Hence
\begin{equations*}[rL1l]
  E_{\mathrm{cont}}&=E & \text{on }D^{n-1}\times(-1,1)_z\times Y,\\
  E_{\mathrm{cont}}&=E_{\{n\}}^\pm\times\{\pm z>1-\delta\} & \text{on }D^{n-1}\times\{\pm z>1-\delta\}\times Y.
\end{equations*}

\emph{Step~2: $\mathcal F\in\Past^{\geq d}(\FlagR{n}\times Y')$ with end radius $R'=\varrho^{-1}(1-\delta/2)$.}
Write $w_s(z)=\min\{z,s\}$ for all $-1-\delta<z<1+\delta$ and $-1\leq s\leq1$, and consider the PL map
\[
  \Phi\colon(-1-\delta,1+\delta)^n\times Y'\longrightarrow(-1-\delta,1+\delta)^n\times Y,
  \qquad
  (x',z,t,p,s)\longmapsto\bigl(x',w_s(z),t,p\bigr).
\]
Every stratum of $E^{\mathrm{unm}}$ has relative spatial dimension $b\geq d\geq1$.
Since $\Phi$ preserves $t$ and changes only the last spatial coordinate by a function of $(z,s)$, it is trailing by \lk{section*.1480}{Lemma\nobreakspace 13.5.6\null \nobreakspace\textup{{\textup  {(ii)}}\null }} with $I=\{n\}$.
By \lk{section*.1489}{Lemma\nobreakspace 13.5.9\null \nobreakspace\textup{{\textup  {(ii)}}\null }} and \lk{section*.1381}{Lemma\nobreakspace 13.3.3\null \nobreakspace\textup{{\textup  {(i)}}\null }}, $\operatorname{MinDef}(E)^\circ=(\Phi^*E^{\mathrm{unm}})|_{\mathring D^n\times Y'}$ is flagged-stratified of dimension threshold $d$.
Put $\mathcal F=(\varrho^n\times\id_{Y'})^*(\operatorname{MinDef}(E)^\circ)$ on $\FlagR{n}\times Y'$, a flagged-stratified family of dimension threshold $d$ (\lk{proposition.13.5.3}{Proposition\nobreakspace 13.5.3\null }, \lk{lemma.13.5.4}{Lemma\nobreakspace 13.5.4\null }).
We check that $R'=\varrho^{-1}(1-\delta/2)>0$ is an end radius of $\mathcal F$, equivalently that for every $1\leq i\leq n$ and every $\epsilon\in\{-,+\}$, the partition $\operatorname{MinDef}(E)^\circ$ is independent of $x_i$ on $\{\epsilon x_i>1-\delta/2\}\times Y'$:
\begin{enumerate}[label=\textup{(\alph*)}]
  \item for $i<n$, $\Phi$ fixes $x_i$ inside $\{\epsilon x_i>1-\delta\}$, where $E^{\mathrm{unm}}$ is independent of $x_i$;
  \item for $i=n$ and $\epsilon=-$, every $z\in(-1,-1+\delta/2)$ satisfies $w_s(z)\leq z<-1+\delta$, where $E^{\mathrm{unm}}$ is independent of $z$;
  \item for $i=n$ and $\epsilon=+$, for every $z\in(1-\delta/2,1)$ either $s\leq1-\delta/2$, in which case $w_s(z)=s$ is constant in $z$, or $s>1-\delta/2$, in which case $w_s(z)\in(1-\delta/2,1)\subset(1-\delta,1)$, where $E^{\mathrm{unm}}$ is independent of $z$.
\end{enumerate}
In every case, varying $x_i$ inside $\{\epsilon x_i>1-\delta/2\}$ traces a connected segment mapping under $\Phi$ into one stratum of $E^{\mathrm{unm}}$, hence lying in one stratum of $\operatorname{MinDef}(E)^\circ$.
Thus $\mathcal F\in\Past^{\geq d}(\FlagR{n}\times Y')$ with end radius $R'$ (\lk{definition.13.6.2}{Definition\nobreakspace 13.6.2\null }), so its closed-cube extension $\widehat{\mathcal F}$ lies in $\Norm^{\geq d}_{n,k}(K\times[-1,1]_s)$ with collar width $\delta/2$ (\lk{theorem.13.8.11}{Theorem\nobreakspace 13.8.11\null }, \lk{section*.1541}{Proposition\nobreakspace 13.8.13\null \nobreakspace\textup{{\textup  {(i)}}\null }}).

\emph{Step~3: $\operatorname{MinDef}(E)=\widehat{\mathcal F}$.}
Fix $\rho\in(1-\delta/2,1)$ with $\varrho^{-1}(\rho)>R'$, and fix a signed open face $\mathring D^n_{M,\mu}$ of $D^n$ ($M\subseteq\{1,\ldots,n\}$, $\mu\in\{-,+\}^M$, \lk{notation.13.8.1}{Notation\nobreakspace 13.8.1\null }).
Put $M'=M\setminus\{n\}$ and $\mu'=\mu|_{M'}$.
Writing points of $\mathring D^n_{M,\mu}\subseteq D^{n-1}\times D^1_z$ as $u=(u',u_n)$, define $f_0,f_\rho\colon\mathring D^n_{M,\mu}\times Y'\to(-1-\delta,1+\delta)^n\times Y$ by
\begin{equations*}[rL]
  f_0(u,t,p,s)&=\bigl(u',w_s(u_n),t,p\bigr),\\
  f_\rho(u,t,p,s)&=\bigl(\eta_{M',\rho}^{\mu'}(u'),w_s(z_\rho(u_n)),t,p\bigr),
\end{equations*}
where for each $j\in M'$, $\eta_{M',\rho}^{\mu'}$ replaces $u_j=\mu_j$ by $\mu_j\rho$, and $z_\rho(u_n)$ equals $u_n$ when $n\notin M$ and $\mu_n\rho$ when $n\in M$.
By \lk{construction.13.8.5}{Construction\nobreakspace 13.8.5\null }, \lk{lemma.13.6.8}{Lemma\nobreakspace 13.6.8\null }, and \lk{section*.1381}{Lemma\nobreakspace 13.3.3\null \nobreakspace\textup{{\textup  {(i)}}\null }}, we have
\[
  \operatorname{MinDef}(E)|_{\mathring D^n_{M,\mu}\times Y'}=f_0^*E^{\mathrm{unm}},
  \qquad
  \widehat{\mathcal F}|_{\mathring D^n_{M,\mu}\times Y'}=(\Psi_M^\mu)^*(\mathcal F_M^\mu)=f_\rho^*E^{\mathrm{unm}}.
\]
At every $(u,t,p,s)\in\mathring D^n_{M,\mu}\times Y'$, the points $f_0(u,t,p,s)$ and $f_\rho(u,t,p,s)$ agree outside $M'\cup\{n\}$, and for each $j\in M'$ both have $j$th coordinate in $\{\mu_j x_j>1-\delta\}$.
In coordinate $n$, they coincide when $n\notin M$ or when $n\in M$, $\mu_n=+$, and $s\leq\rho$; in the remaining cases ($n\in M$ with $\mu_n=-$, or $n\in M$ with $\mu_n=+$ and $s>\rho$), both have $n$th coordinate in $\{\mu_n z>1-\delta\}$.
For every stratum $S$ of $E^{\mathrm{unm}}$, changing one coordinate at a time inside these collar regions yields $f_0^{-1}(S)=f_\rho^{-1}(S)$; hence $\operatorname{MinDef}(E)|_{\mathring D^n_{M,\mu}\times Y'}=\widehat{\mathcal F}|_{\mathring D^n_{M,\mu}\times Y'}$.
Because both partitions refine the signed open faces of $D^n$, we obtain $\operatorname{MinDef}(E)=\widehat{\mathcal F}\in\Norm^{\geq d}_{n,k}(K\times[-1,1]_s)$ with collar width $\delta/2$.

\emph{Step~4: collar profiles, endpoints, and naturality.}
Because $w_s(1)=s$, \lk{lemma.13.8.8}{Lemma\nobreakspace 13.8.8\null }, \lk{lemma.13.8.10}{Lemma\nobreakspace 13.8.10\null }, and \lk{section*.1381}{Lemma\nobreakspace 13.3.3\null \nobreakspace\textup{{\textup  {(i)}}\null }} identify the $(\{n\},+)$-collar profile of $\operatorname{MinDef}(E)$ as $(\zeta_{\{n\}}^+\times\id_{Y'})^*\operatorname{MinDef}(E)=E_{\mathrm{cont}}|_{z=s}$.
Since $r_{\{n\}}=\max\{d,1\}-1=d-1$, \lk{section*.1542}{Proposition\nobreakspace 13.8.13\null \nobreakspace\textup{{\textup  {(ii)}}\null }} places $E_{\mathrm{cont}}|_{z=s}\in\Norm^{\geq d-1}_{n-1,k}(K\times[-1,1]_s)$, proving~\lk{section*.1657}{\textup{{\textup  {(i)}}\null }}.

Adding $\{z=\pm1\}$ to $E_{\mathrm{cont}}$ and taking rowwise connected components recovers $E$ by Step~1.
Since $w_1(z)=z$, we obtain $\operatorname{MinDef}_1(E)=E$.
Since $w_{-1}(z)=-1$ and $E_{\mathrm{cont}}|_{z=-1}=\partial_{\{n\}}^-E$, we obtain $\operatorname{MinDef}_{-1}(E)=\operatorname{Infl}_n(\partial_{\{n\}}^-E)$.
If $E|_{K_0}=F\times[-1,1]_{\mathrm{st}}$, then $E_{\mathrm{cont}}|_{K_0}=F\times[-1,1]_z$ by the claim of Step~1, because $\beta_\delta$ maps $[-1,1]$ into the single piece $(-1,1)$ (\lk{section*.1382}{Lemma\nobreakspace 13.3.3\null \nobreakspace\textup{{\textup  {(ii)}}\null }}).
Pulling back along $(z,s)\mapsto w_s(z)$ and refining by $\{z=\pm1\}$ gives $F\times[-1,1]_{\mathrm{st}}\times[-1,1]_s$.
This proves~\lk{section*.1658}{\textup{{\textup  {(ii)}}\null }}.

For nonempty $J\subseteq\{1,\ldots,n-1\}$, the restriction $\partial_J^\epsilon E$ has threshold at least $n-\min J+1-\abs{J}\geq1$ (\lk{notation.13.6.5}{Notation\nobreakspace 13.6.5\null }), so its minimum deformation is defined.
For $\alpha\colon[\ell]\to[k]$, $f\colon K'\to K$, and $(J,\epsilon)$, the map $\Phi$ commutes with $\alpha$, $f$, and $\zeta_J^\epsilon$ (which fixes $z$ and pulls $E_{\mathrm{cont}}$ back to $(\partial_J^\epsilon E)_{\mathrm{cont}}$).
Therefore \lk{section*.1384}{Lemma\nobreakspace 13.3.3\null \nobreakspace\textup{{\textup  {(iv)}}\null }} and \lk{lemma.13.8.8}{Lemma\nobreakspace 13.8.8\null }, \lk{lemma.13.8.10}{Lemma\nobreakspace 13.8.10\null } yield the three equations of~\lk{section*.1659}{\textup{{\textup  {(iii)}}\null }}.
\end{proof}

\begin{theorem}[Slab insertion is a simplicial homotopy equivalence]
\label{thm:arrgen-normal-inflation}
Let $n\geq1$, $k\geq0$, and $1\leq d\leq n$.
Last-coordinate slab insertion
\[
  \operatorname{Infl}_n\colon\Norm^{\geq d-1}_{n-1,k}\xrightarrow{\;\simeq\;}\Norm^{\geq d}_{n,k}
\]
(\lk{construction.14.3.5}{Construction\nobreakspace 14.3.5\null }, \lk{section*.1652}{Lemma\nobreakspace 14.3.6\null \nobreakspace\textup{{\textup  {(ii)}}\null }}) is an external simplicial homotopy equivalence with retraction $\partial_{\{n\}}^-$.
The homotopy is stationary on $\im(\operatorname{Infl}_n)$ and strictly natural in every directed operator $\alpha\colon[\ell]\to[k]$.
\end{theorem}
\begin{proof}[prf:arrgen-normal-inflation]
We have $\partial_{\{n\}}^-\circ\operatorname{Infl}_n=\id$ by \lk{section*.1652}{Lemma\nobreakspace 14.3.6\null \nobreakspace\textup{{\textup  {(ii)}}\null }}.
For $p\geq0$, $E\in\Norm^{\geq d}_{n,k,p}$, and monotone $\theta\colon[p]\to[1]$, define $\sigma_\theta\colon\Delta^p\to\Delta^p\times[-1,1]_s$ by $\sigma_\theta(q)=(q,2\abs{\theta}(q)-1)$, where $\abs{\theta}(q)=\sum_{\theta(j)=1}q_j$.
By \lk{lemma.14.3.9}{Lemma\nobreakspace 14.3.9\null } and \lk{section*.1553}{Theorem\nobreakspace 13.9.1\null \nobreakspace\textup{{\textup  {(iv)}}\null }}, setting $h(E,\theta)=(\id_{\DSt{k}}\times\sigma_\theta)^*\operatorname{MinDef}(E)$ defines an external simplicial homotopy from $\operatorname{Infl}_n\circ\partial_{\{n\}}^-$ to $\id$ that is stationary on $\im(\operatorname{Infl}_n)$ and strictly natural in $\alpha\colon[\ell]\to[k]$.
\end{proof}

\begin{corollary}[Iterated slab insertion is a simplicial homotopy equivalence]
\label{cor:arrgen-iterated-inflation}
For all $m,k,t\geq0$ and $0\leq v\leq m$, the $t$-fold last-coordinate insertion
\[
  \operatorname{Infl}^t\colon\Norm^{\geq v}_{m,k}\xrightarrow{\;\simeq\;}\Norm^{\geq v+t}_{m+t,k}
\]
(\lk{section*.1649}{Construction\nobreakspace 14.3.5\null \nobreakspace\textup{{\textup  {(1)}}\null }}) is an external simplicial homotopy equivalence commuting strictly with every directed operator $\alpha\colon[\ell]\to[k]$.
\end{corollary}
\begin{proof}[prf:arrgen-iterated-inflation]
For $t=0$ we have $\operatorname{Infl}^0=\id$.
For $t\geq1$, compose the directed-natural external simplicial homotopy equivalences $\operatorname{Infl}_{m+s}\colon\Norm^{\geq v+s-1}_{m+s-1,k}\xrightarrow{\simeq}\Norm^{\geq v+s}_{m+s,k}$ of \lk{theorem.14.3.10}{Theorem\nobreakspace 14.3.10\null } for $s=1,\ldots,t$.
\end{proof}

\begin{definition}[Normal grid complexes]
\label{def:arrgen-typed-grids}
Let $n,k\geq0$ and $0\leq r\leq n$.
\begin{enumerate}[label=\textup{(\arabic*)}]
  \item\ilb{item:arrgen-typed-grids-closed-grid-cells-normal-family-limits}
    For $n\geq1$, let $\cG$ be a finite rectangular grid on $D=\prod_{i=1}^n[a_i,b_i]$, given in each coordinate $i$ by a finite list $a_i=t_{i,0}<\cdots<t_{i,m_i}=b_i$ (or a degenerate singleton $[a_i,a_i]$).
    Let $\operatorname{Box}(\cG)$ be the finite poset of closed grid cells $I=\prod_{i=1}^n I_i$, where each $I_i$ is $[t_{i,j-1},t_{i,j}]$ or $\{t_{i,j}\}$, ordered by a unique arrow $I\to I'$ whenever $I'\subseteq I$.
    Grade $\operatorname{Box}(\cG)$ by $\dim I=n-\abs{J(I)}$, where $J(I)=\{i\in\{1,\ldots,n\}:I_i\text{ is a singleton}\}$.
    Using the ordered affine identifications $I\cong D^{n-\abs{J(I)}}$ deleting $J(I)$ in order (\lk{convention.14.3.3}{Convention\nobreakspace 14.3.3\null }), define the simplicial set
    \[
      \Grid^{\geq r}_k(\cG)=\lim_{I\in\operatorname{Box}(\cG)}\Norm^{\geq r_{J(I)}}_{n-\abs{J(I)},k}
    \]
    along the collar-profile restrictions of \lk{definition.13.8.7}{Definition\nobreakspace 13.8.7\null } and \lk{section*.1542}{Proposition\nobreakspace 13.8.13\null \nobreakspace\textup{{\textup  {(ii)}}\null }}.
  \item\ilb{item:arrgen-typed-grids-integer-normal-arrays}
    For $m=(m_1,\ldots,m_n)\in(\Delta^{\op})^n$ with $m_i\geq0$, write $\cG_m$ for the integer grid on $\prod_{i=1}^n[0,m_i]$ (subdivided at $0,\ldots,m_i$, with $[0,0]=\{0\}$), write $\operatorname{Box}(m)=\operatorname{Box}(\cG_m)$, and set
    \[
      \Grid^{\geq r}_{n,k}(m)=\Grid^{\geq r}_k(\cG_m),
      \qquad
      \Grid^{\geq0}_{0,k}()=\Norm_{0,k}=\Delta^0.
    \]
\end{enumerate}
\end{definition}

\begin{lemma}[Integer-grid complexes at the multi-indices $\mathbf1_J$]
\label{lem:arrgen-integer-grid-corners}
Let $n\geq1$, $k\geq0$, $0\leq r\leq n$, and $J\subseteq\{1,\ldots,n\}$, with $\mathbf1_J$ as in \lk{notation.14.2.4}{Notation\nobreakspace 14.2.4\null } and $r_\varnothing=r$ (\lk{convention.14.3.3}{Convention\nobreakspace 14.3.3\null }).
Evaluation at the cell $I_J\in\operatorname{Box}(\mathbf1_J)$ with $(I_J)_i=\{0\}$ for $i\in J$ and $(I_J)_i=[0,1]$ for $i\notin J$ is an isomorphism
\[
  \Grid^{\geq r}_{n,k}(\mathbf1_J)\xrightarrow{\;\cong\;}\Norm^{\geq r_J}_{n-\abs{J},k}.
\]
In particular, $\Grid^{\geq r}_{n,k}(1^n)\cong\Norm^{\geq r}_{n,k}$ and $\Grid^{\geq r}_{n,k}(0^n)=\Delta^0$.
\end{lemma}
\begin{proof}[prf:arrgen-integer-grid-corners]
Every cell $I\in\operatorname{Box}(\mathbf1_J)$ has $I_i=\{0\}$ for $i\in J$ and $I_i\subseteq[0,1]$ for $i\notin J$, so $I\subseteq I_J$.
Hence $I_J$ is initial in $\operatorname{Box}(\mathbf1_J)$ (\lk{section*.1663}{Definition\nobreakspace 14.3.12\null \nobreakspace\textup{{\textup  {(1)}}\null }}), with $J(I_J)=J$, and the limit defining $\Grid^{\geq r}_{n,k}(\mathbf1_J)$ is evaluation at $I_J$.
At $J=\varnothing$ this gives $\Norm^{\geq r}_{n,k}$.
At $J=\{1,\ldots,n\}$ it gives $\Norm^{\geq r_J}_{0,k}=\Norm_{0,k}=\Delta^0$, since $r_J=\max\{r,n\}-n=0$ (\lk{definition.13.8.7}{Definition\nobreakspace 13.8.7\null }).
\end{proof}

\needspace{5\baselineskip}
\begin{lemma}[Reedy fibrancy of normal grid diagrams]
\label{lem:arrgen-grid-reedy}
Let $n\geq1$, $k\geq0$, $0\leq r\leq n$, and let $\cG$ be a finite rectangular grid as in \lk{definition.14.3.12}{Definition\nobreakspace 14.3.12\null }.
Then:
\begin{enumerate}[label=\textup{(\roman*)}]
  \item\ilb{item:arrgen-grid-reedy-kan-fibrancy-derived-limits}
    $\Grid^{\geq r}_k(\cG)$ (and in particular $\Grid^{\geq r}_{n,k}(m)$ for every $m\in(\Delta^{\op})^n$) is a Kan complex whose strict evaluation cone represents its derived limit in $\Spa$;
  \item\ilb{item:arrgen-grid-reedy-restriction-face-closed-grids-fibration}
    for every face-closed subposet $\cB'\subseteq\operatorname{Box}(\cG)$, restriction $\Grid^{\geq r}_k(\cG)\to\lim_{I\in\cB'}\Norm^{\geq r_{J(I)}}_{n-\abs{J(I)},k}$ is a Kan fibration;
  \item\ilb{item:arrgen-grid-reedy-objectwise-equivalences-induce-equivalences-limits}
    every natural objectwise weak equivalence between two such matching-fibrant diagrams induces a weak equivalence of strict limits.
\end{enumerate}
\end{lemma}
\begin{proof}[prf:arrgen-grid-reedy]
We show that the diagram $I\mapsto\Norm^{\geq r_{J(I)}}_{n-\abs{J(I)},k}$ on the finite inverse category $\operatorname{Box}(\cG)$ (with degree $I\mapsto\dim I$) satisfies the matching-fibration hypothesis of \lk{theorem.13.1.3}{Theorem\nobreakspace 13.1.3\null }.
For every cell $I\in\operatorname{Box}(\cG)$ with $J=J(I)$, the proper subcells $I'\subsetneq I$ correspond bijectively to the proper signed faces $\cF_{n-\abs{J}}$ of $I\cong D^{n-\abs{J}}$.
If $J(I')=J\amalg K$, the corresponding face has index set $K^{\setminus J}$ and threshold $(r_J)_{K^{\setminus J}}=r_{J\cup K}$ (\lk{section*.1509}{Lemma\nobreakspace 13.6.6\null \nobreakspace\textup{{\textup  {(ii)}}\null }}), where $r_\varnothing=r$.
Hence the matching map at $I$ is $\partial\colon\Norm^{\geq r_J}_{n-\abs{J},k}\to\ProfOp^{\geq r_J}_{n-\abs{J},k}$, which is a Kan fibration between Kan complexes by \lk{theorem.13.11.21}{Theorem\nobreakspace 13.11.21\null }\lk{section*.1613}{\textup{{\textup  {(i)}}\null }}--\lk{section*.1614}{\textup{{\textup  {(ii)}}\null }}.
All three clauses follow from \lk{theorem.13.1.3}{Theorem\nobreakspace 13.1.3\null }.
\end{proof}

\section{Moving normal arrays}\label{sec:arrgen-moving-arrays}

We allow the grid coordinates of a normal grid complex to move along PL functions on $\Delta^p$, obtaining the moving normal arrays $\Mov^{\geq r}_{n,k}(m)$ (\lk{definition.14.4.2}{Definition\nobreakspace 14.4.2\null }).
They carry strict unit data in every spatial direction (\lk{proposition.14.4.18}{Proposition\nobreakspace 14.4.18\null }).
Hence they extend along \lk{lemma.14.4.9}{Lemma\nobreakspace 14.4.9\null } to reduced $n$-fold Segal spaces $\ArrayR{n}^{\geq r}_k$ (\lk{construction.14.4.21}{Construction\nobreakspace 14.4.21\null }, \lk{proposition.14.4.22}{Proposition\nobreakspace 14.4.22\null }).

\begin{definition}[Moving grid lists and charts]
\label{def:arrgen-moving-grid-lists}
For every $m_0\geq0$, let $\operatorname{List}_{m_0}\in\sSet$ be the simplicial set whose $p$-simplices are the \emph{moving grid lists} of length $m_0$ on $\Delta^p$: tuples of PL functions $0\leq a_0<a_1<\cdots<a_{m_0}\leq1$ on $\Delta^p$, with simplicial operators given by pullback along $\abs{\beta}$ for $\beta\colon[p']\to[p]$.
Let $\Chart_{m_0}\in\sSet$ be the simplicial set whose $p$-simplices are the \emph{charts} $\phi\colon[0,m_0]\times\Delta^p\to[0,1]$: jointly PL maps strictly increasing in the first variable whose graph map $(y,q)\mapsto(\phi(y,q),q)$ has a jointly PL inverse on its image.
For $m_0=0$, a chart is a PL function $\Delta^p\to[0,1]$.
Integer evaluation defines a map of simplicial sets $\Chart_{m_0}\to\operatorname{List}_{m_0}$, $\phi\mapsto(\phi(j,-))_{j=0}^{m_0}$.
\end{definition}

\begin{definition}[Moving normal arrays]
\label{def:arrgen-moving-arrays}
Fix $n,k\geq0$, $0\leq r\leq n$, and $m=(m_1,\ldots,m_n)\in(\Delta_{\inj}^{\op})^n$ (\lk{notation.14.2.4}{Notation\nobreakspace 14.2.4\null }).
\begin{enumerate}[label=\textup{(\arabic*)}]
  \item\ilb{item:arrgen-moving-arrays-cells-carriers}
    For $n\geq1$ and $a=(a_{1,\bullet},\ldots,a_{n,\bullet})\in\prod_{i=1}^n(\operatorname{List}_{m_i})_p$ (\lk{definition.14.4.1}{Definition\nobreakspace 14.4.1\null }), each integer cell $I^0\in\operatorname{Box}(m)$ (\lk{definition.14.3.12}{Definition\nobreakspace 14.3.12\null }) determines a closed moving cell $I$ by setting $I_i=[a_{i,j-1},a_{i,j}]$ when $I_i^0=[j-1,j]$ and $I_i=\{a_{i,j}\}$ when $I_i^0=\{j\}$, with $J(I)=J(I^0)$.
    Its \emph{carrier} is the subset
    \[
      \angles{I}=\bigl\{(x,t,q)\in[0,1]^n\times\DSt{k}\times\Delta^p:x_i\in I_i(q)\text{ for every }1\leq i\leq n\bigr\}.
    \]
    We stratify $\angles{I}$ by its directed rows and the relatively open faces of the moving cell, which are determined by whether $x_i$ is the lower end, the upper end, or an interior point of $I_i(q)$ in each coordinate $i\notin J(I)$.
    For the integer cell $I^0$, we write $\angles{I^0}=I^0\times\DSt{k}\times\Delta^p$.
  \item\ilb{item:arrgen-moving-arrays-compatible-families-defining}
    Put $\Mov^{\geq0}_{0,k}()=\Norm_{0,k}=\Delta^0$.
    For $n\geq1$, a family $E=(E_I)_{I^0\in\operatorname{Box}(m)}$ of substratifications $E_I$ of $\angles{I}$ (\lk{definition.13.2.11}{Definition\nobreakspace 13.2.11\null }) is \emph{compatible} if $E_I|_{\angles{I'}}=E_{I'}$ whenever $I'\subseteq I$.
    Let $\Mov^{\geq r}_{n,k}(m)_p$ be the set of pairs $(a,E)$ consisting of $a\in\prod_{i=1}^n(\operatorname{List}_{m_i})_p$ and a compatible family $E=(E_I)_{I^0\in\operatorname{Box}(m)}$ that admits a chart tuple $\phi=(\phi_1,\ldots,\phi_n)\in\prod_{i=1}^n(\Chart_{m_i})_p$ of $a$ satisfying the chart condition
    \[
      \phi^*E=\bigl(\Phi|_{\angles{I^0}}^*E_I\bigr)_{I^0}\in\Grid^{\geq r}_{n,k}(m)_p
      \qquad(\lk{definition.14.3.12}{Definition\nobreakspace 14.3.12\null }),
    \]
    where $\Phi(y,t,q)=(\phi_1(y_1,q),\ldots,\phi_n(y_n,q),t,q)$.
    The chart tuple is not part of the data $(a,E)$.
    For $(a,E)\in\Mov^{\geq r}_{n,k}(1^n)_p$ with ambient moving root rectangle $D_a=\prod_{i=1}^n[a_{i,0},a_{i,1}]$, the \emph{initial-source vertex fibres} of $(a,E)$ are the restrictions $(e_0^*E)_q$ on $D_a(q)$ at the vertices $q\in\Delta^p$.
\end{enumerate}
\end{definition}

\begin{lemma}[Chart independence and contractibility of moving grid lists]
\label{lem:arrgen-charts}
Let $m_0,p\geq0$.
\begin{enumerate}[label=\textup{(\roman*)}]
  \item\ilb{item:arrgen-charts-existence-independence-moving-grid}
    Every moving grid list $a\in(\operatorname{List}_{m_0})_p$ admits a chart in $(\Chart_{m_0})_p$ (\lk{definition.14.4.1}{Definition\nobreakspace 14.4.1\null }).
  \item\ilb{item:arrgen-charts-independence}
    In \lk{definition.14.4.2}{Definition\nobreakspace 14.4.2\null }, for every $a\in\prod_{i=1}^n(\operatorname{List}_{m_i})_p$, every compatible family $E=(E_I)_{I^0\in\operatorname{Box}(m)}$, and every pair of chart tuples $\phi,\psi\in\prod_{i=1}^n(\Chart_{m_i})_p$ of $a$, one has $\phi^*E\in\Grid^{\geq r}_{n,k}(m)_p$ if and only if $\psi^*E\in\Grid^{\geq r}_{n,k}(m)_p$.
  \item\ilb{item:arrgen-charts-contractibility-chart-grid-list-spaces}
    Both $\Chart_{m_0}$ and $\operatorname{List}_{m_0}$ are contractible Kan complexes, and integer evaluation $\Chart_{m_0}\to\operatorname{List}_{m_0}$ is a trivial Kan fibration.
\end{enumerate}
\end{lemma}
\begin{proof}[prf:arrgen-charts]
\emph{Assertion~\lk{section*.1672}{\textup{{\textup  {(i)}}\null }}.}
If $m_0=0$, then $\phi=a_0$ is the unique chart.
If $m_0\geq1$, applying \lk{section*.1644}{Lemma\nobreakspace 14.3.2\null \nobreakspace\textup{{\textup  {(i)}}\null }} on $(\Delta^p,\varnothing)$ from the constant sheets $0<\cdots<m_0$ to $a_0<\cdots<a_{m_0}$ produces $\phi\in(\Chart_{m_0})_p$.

\emph{Assertion~\lk{section*.1673}{\textup{{\textup  {(ii)}}\null }}.}
Let $\phi,\psi$ be two chart tuples of the same moving grid $a$, and let $1\leq i\leq n$ with $m_i\geq1$.
The graph maps of $\phi_i$ and $\psi_i$ are PL isomorphisms onto the same slab (\lk{definition.14.4.1}{Definition\nobreakspace 14.4.1\null }, \lk{definition.11.1.7}{Definition\nobreakspace 11.1.7\null }).
Hence the transition $\phi_i^{-1}\circ\psi_i$ is a jointly PL strictly increasing automorphism of $[0,m_i]\times\Delta^p$ over $\Delta^p$ fixing $\{0,\ldots,m_i\}$.
By \lk{section*.1651}{Lemma\nobreakspace 14.3.6\null \nobreakspace\textup{{\textup  {(i)}}\null }}, pulling back along $\phi^{-1}\circ\psi$ acts bijectively on $\Grid^{\geq r}_{n,k}(m)_p$, which yields the equivalence.

\emph{Assertion~\lk{section*.1674}{\textup{{\textup  {(iii)}}\null }}.}
The set of lists $0\leq a_0<\cdots<a_{m_0}\leq1$ in $\R^{m_0+1}$ is convex.
For $p=0$, choose a fixed list.
For $p\geq1$, a map from $\partial\Delta^p$ to $\operatorname{List}_{m_0}$ is a PL map into this convex set on $\partial\Delta^p$; coning it to a fixed list at the barycentre yields a PL extension to $\Delta^p$ satisfying all strict inequalities (\lk{proposition.A.11.2}{Proposition\nobreakspace A.11.2\null }, \lk{proposition.A.11.8}{Proposition\nobreakspace A.11.8\null }).
Thus $\operatorname{List}_{m_0}\to\Delta^0$ is a trivial Kan fibration by \lk{proposition.A.9.10}{Proposition\nobreakspace A.9.10\null }.
For $\Chart_{m_0}\to\operatorname{List}_{m_0}$, we have $\Chart_0=\operatorname{List}_0$, and for $m_0\geq1$ every boundary lifting problem over a given moving grid list on $\Delta^p$ admits a solution by \lk{section*.1644}{Lemma\nobreakspace 14.3.2\null \nobreakspace\textup{{\textup  {(i)}}\null }}.
Hence $\Chart_{m_0}\to\operatorname{List}_{m_0}$ is a trivial Kan fibration, and both $\Chart_{m_0}$ and $\operatorname{List}_{m_0}$ are contractible Kan complexes.
\end{proof}

\begin{construction}[Operators on moving normal arrays]
\label{con:arrgen-moving-array-operators}
Fix $n\geq1$, $k\geq0$, $0\leq r\leq n$, $m=(m_1,\ldots,m_n)\in(\Delta_{\inj}^{\op})^n$, and $(a,E)\in\Mov^{\geq r}_{n,k}(m)_p$ (\lk{definition.14.4.2}{Definition\nobreakspace 14.4.2\null }).
\begin{enumerate}[label=\textup{(\arabic*)}]
  \item\ilb{item:arrgen-moving-array-operators-external-directed-threshold}
    For an external operator $\beta\colon[p']\to[p]$, set
    \[
      \beta^*(a,E)=\Bigl(a\circ\abs{\beta},\;\bigl((\id_{[0,1]^n\times\Delta^k}\times\abs{\beta})^*E_I\bigr)_I\Bigr).
    \]
    For a directed operator $\alpha\colon[\ell]\to[k]$, let $\alpha^*(a,E)$ keep the moving grid $a$ and replace each $E_I$ by its base change along $\id_{[0,1]^n}\times\abs{\alpha}\times\id_{\Delta^p}$.
    The pieces of this base change over a row $\Row_s^\ell\times\Delta^p$ are the connected components of the inverse images of the strata of $E_I$ in that row.
    For $r\leq r'$, the threshold inclusion sends $(a,E)\in\Mov^{\geq r'}_{n,k}(m)_p$ to $(a,E)\in\Mov^{\geq r}_{n,k}(m)_p$.
  \item\ilb{item:arrgen-moving-array-operators-spatial}
    For $1\leq i\leq n$ and an injective monotone map $\theta\colon[\ell]\to[m_i]$, let $\theta^*a$ replace the $i$th moving grid list of $a$ by $a_{i,\theta(0)}<\cdots<a_{i,\theta(\ell)}$.
    Define the cell family $\theta^*E$ on $\theta^*a$ by keeping the existing point cells on $\{x_i=a_{i,\theta(j)}\}$ ($0\leq j\leq\ell$) and, for $\ell\geq1$ and $1\leq j\leq\ell$, forming on each interval cell $[a_{i,\theta(j-1)},a_{i,\theta(j)}]_i\times\tau$ the partition obtained from the union of the cells of $E$ over $[a_{i,h-1},a_{i,h}]_i\times\tau$ ($\theta(j-1)<h\leq\theta(j)$) by forgetting the interior faces $\{x_i=a_{i,h}\}$ ($\theta(j-1)<h<\theta(j)$) and taking connected components on each row $\Row_s^k\times\Delta^p$.
\end{enumerate}
\end{construction}

\begin{lemma}[Functoriality of moving normal arrays]
\label{lem:arrgen-moving-arrays-functor}
Fix $n\geq1$.
The operators of \lk{construction.14.4.4}{Construction\nobreakspace 14.4.4\null } preserve $\Mov^{\geq r}_{n,k}(m)$, satisfy the composition laws in each variable, commute in distinct variables, respect restriction to the retained faces of the resulting cells, and assemble into a strict functor
\[
  \Mov^{\geq\bullet}_{n,\bullet}\colon(\Delta_{\inj}^{\op})^n\times\Delta^{\op}\times[n]^{\op}\longrightarrow\sSet,
  \qquad
  (m,[k],r)\longmapsto\Mov^{\geq r}_{n,k}(m),
\]
in which each threshold inclusion $\Mov^{\geq r'}_{n,k}(m)\subseteq\Mov^{\geq r}_{n,k}(m)$ ($r\leq r'$) is a union of connected components.
\end{lemma}
\begin{proof}[prf:arrgen-moving-arrays-functor]
Let $(a,E)\in\Mov^{\geq r}_{n,k}(m)_p$ with chart tuple $\phi$ (\lk{section*.1672}{Lemma\nobreakspace 14.4.3\null \nobreakspace\textup{{\textup  {(i)}}\null }}), and put $G=\phi^*E\in\Grid^{\geq r}_{n,k}(m)_p$.

\emph{Step~1: external, directed, and threshold operators.}
For $\alpha\colon[\ell]\to[k]$ and $\beta\colon[p']\to[p]$, put $g=\abs{\alpha}\times\abs{\beta}\colon\DSt{\ell}\times\Delta^{p'}\to\DSt{k}\times\Delta^p$, which sends every row into a row (\lk{lemma.11.4.9}{Lemma\nobreakspace 11.4.9\null }).
Precomposing $\phi$ with $\abs{\beta}$ in the parameter gives a chart tuple of $a\circ\abs{\beta}$ with associated map $\Phi_g$.
If $\widetilde g$ is the map of moving carriers induced by $g$, then
\[
  \widetilde g\circ\Phi_g=\Phi\circ(\id\times g).
\]
By \lk{section*.1381}{Lemma\nobreakspace 13.3.3\null \nobreakspace\textup{{\textup  {(i)}}\null }} on each row, the base change $\widetilde g^*E$ has chart pullback $g^*G$.
The cells of $g^*G$ are normal with the same thresholds and matching profiles (\lk{section*.1553}{Theorem\nobreakspace 13.9.1\null \nobreakspace\textup{{\textup  {(iv)}}\null }}), so $\alpha^*$ and $\beta^*$ preserve $\Mov^{\geq r}_{n,k}(m)$.
The same rowwise composition gives their composition laws and shows that they commute.
Threshold inclusions leave the data unchanged.

\emph{Step~2: injective spatial operators.}
For an injective map $\theta\colon[\ell]\to[m_i]$, let $\tau_\theta\colon[0,\ell]\to[0,m_i]$ be affine on each unit interval with $\tau_\theta(j)=\theta(j)$ ($\tau_\theta(0)=\theta(0)$ if $\ell=0$).
Then $(\phi_i\circ(\tau_\theta\times\id),\phi_{\neq i})$ is a chart tuple of $\theta^*a$.
In this chart, point cells are unchanged and keep threshold $r_{J'\cup\{i\}}$.
Each interval cell $[j-1,j]_i\times\tau$ ($\ell\geq1$, $\tau$ fixing $J'\not\ni i$) is the affine rescaling of the family obtained from the cells of $G$ over $[\theta(j-1),\theta(j)]_i\times\tau$ by gluing across the interior faces $\{x_i=h\}$ one at a time.
It belongs to $\Norm^{\geq r_{J'}}_{n-\abs{J'},k}(\Delta^p)$ by \lk{lemma.14.3.6}{Lemma\nobreakspace 14.3.6\null }\lk{section*.1651}{\textup{{\textup  {(i)}}\null }},\lk{section*.1653}{\textup{{\textup  {(iii)}}\null }}.
Its two outer profiles are unchanged and its transverse profiles are the gluings of the transverse profiles, so the new cells match.
Thus $\theta^*(a,E)\in\Mov^{\geq r}_{n,k}(m')_p$.

\emph{Step~3: forgetting interior grid faces is independent of the order.}
Let $Q$ be a closed block whose factors are single marks of the grid or intervals between marks, and fix a row $\Row_s^k\times\Delta^p$.
Let $R$ be the equivalence relation on $Q\times\Row_s^k\times\Delta^p$ whose classes are the strata of the cells of $G$ in $Q$.
For a grid hyperplane $H=\{x_i=h\}$ through the interior of $Q$ in direction $i$ and $\delta>0$, put
\[
  P_H(\delta)=\bigl\{(z,z+ue_i):z\in(Q\cap H)\times\Row_s^k\times\Delta^p,\ 0<\abs{u}<\delta\bigr\},
\]
where $e_i$ is the $i$th unit vector.
If $\delta$ is smaller than the extents of the collars of all cells in $Q$, then each half-segment $\{z+ue_i:0<\pm u<\delta\}$ lies in one stratum.
Hence the equivalence relation $\langle R,P_H(\delta)\rangle$ generated by $R$ and $P_H(\delta)$ does not change when $\delta$ shrinks.

Deleting $H$ glues each stratum $S$ of the common profiles on $H$ to the two collar pieces $S\times(h-\delta,h)_i$ and $S\times(h,h+\delta)_i$, each of which lies in one stratum (\lk{section*.1650}{Construction\nobreakspace 14.3.5\null \nobreakspace\textup{{\textup  {(2)}}\null }}).
The strata after the deletion are therefore the classes of $\langle R,P_H(\delta)\rangle$.
By Step~2 they again form normal cells with matching profiles, so the argument can be repeated.
Deleting a set $\mathcal T$ of such hyperplanes in succession thus gives the classes of
\[
  \bigl\langle R,\ P_H(\delta)\ (H\in\mathcal T)\bigr\rangle
\]
for all sufficiently small $\delta$, and this relation depends only on $\mathcal T$.

\emph{Step~4: strict functoriality.}
Consider a composite of injective spatial operators in one direction, or two such operators in distinct directions in either order.
Every cell of the result is a block $Q$ as in Step~3, obtained by deleting the marks inside $Q$ that the composite omits.
By Step~3, the result depends only on the composite.
The map $\Phi$ and the rescalings of Step~2 preserve coordinate lines and the two sides of each mark, so the same holds for the moving cells.

To compare these operators with base change along $g$ as in Step~1, it suffices to consider one gluing $G^-\cup_iG^+$ across $\{x_i=h\}$ with common profile $C$.
By \lk{section*.1653}{Lemma\nobreakspace 14.3.6\null \nobreakspace\textup{{\textup  {(iii)}}\null }}, it restricts to $G^-$ and $G^+$ on the two open sides and to $C\times(h-\eta,h+\eta)_i$ on a slab around $\{x_i=h\}$.
Restriction to these open sets commutes with $g^*$ (\lk{section*.1384}{Lemma\nobreakspace 13.3.3\null \nobreakspace\textup{{\textup  {(iv)}}\null }}), and the slab pulls back to $g^*C\times(h-\eta,h+\eta)_i$ (\lk{section*.1382}{Lemma\nobreakspace 13.3.3\null \nobreakspace\textup{{\textup  {(ii)}}\null }}).
For $\eta$ small enough, $g^*(G^-\cup_iG^+)$ and $g^*G^-\cup_ig^*G^+$ therefore agree on the three open sets, and they coincide by \lk{lemma.13.3.5}{Lemma\nobreakspace 13.3.5\null }.

Threshold inclusions commute strictly with all operators.
If one vertex of a simplex of $\Mov^{\geq r}_{n,k}(m)$ has threshold $r'$, then in a chart every cell of positive dimension has threshold $r'_J$ at that vertex (\lk{section*.1673}{Lemma\nobreakspace 14.4.3\null \nobreakspace\textup{{\textup  {(ii)}}\null }}), and hence over the whole simplex (\lk{section*.1566}{Lemma\nobreakspace 13.10.6\null \nobreakspace\textup{{\textup  {(i)}}\null }}).
Cells of dimension zero carry no further data.
Hence $\Mov^{\geq r'}_{n,k}(m)\subseteq\Mov^{\geq r}_{n,k}(m)$ is a union of connected components.
\end{proof}

\begin{definition}[Strict unit data]
\label{def:arrgen-strict-unit-data}
Let $\cE$ be a small category, and let $Z\colon\Delta_{\inj}^{\op}\times\cE\to\sSet$ be a diagram of simplicial sets whose realization $\abs{Z}$ is a non-unital category object in $\Fun(\cE,\Spa)$ (\lk{definition.14.2.5}{Definition\nobreakspace 14.2.5\null }).
A \emph{strict unit endpoint diagram} on $Z$ consists of:
\begin{enumerate}[label=\textup{(\arabic*)}]
  \item\ilb{item:arrgen-strict-unit-data-endpoint}
    a functor $Y\colon\cE\to\sSet$ and a natural objectwise weak equivalence $\pi\colon Z_0\to Y$, setting $\partial_\epsilon=\pi d_\epsilon\colon Z_1\to Y$ ($\epsilon\in\{0,1\}$) and equipping the fibre product $Z_1\times_Y Z_1$ along $(\partial_0,\partial_1)$ with the outer map $(\partial_1\pr_1,\partial_0\pr_2)\colon Z_1\times_Y Z_1\to Y\times Y$;
  \item\ilb{item:arrgen-strict-unit-data-maps}
    a natural map $u\colon Z_0\to Z_1$ with $\partial_0u=\pi=\partial_1u$.
\end{enumerate}
In this diagram, the map $Z_1\to Y\times Y$ is $(\partial_1,\partial_0)$.
\begin{enumerate}[label=\textup{(\roman*)}]
  \item\ilb{item:arrgen-strict-unit-data-left}
    \emph{Strict left unit data} consist of a natural map $\sigma^{\mathrm l}\colon Z_1\to Z_2$ and finite chains of natural simplicial homotopies over $Y\times Y$
    \[
      (d_2\sigma^{\mathrm l},d_0\sigma^{\mathrm l})\simeq(ud_1,\id_{Z_1}),
      \qquad d_1\sigma^{\mathrm l}\simeq\id_{Z_1}.
    \]
  \item\ilb{item:arrgen-strict-unit-data-right}
    \emph{Strict right unit data} consist of a natural map $\sigma^{\mathrm r}\colon Z_1\to Z_2$ and finite chains of natural simplicial homotopies over $Y\times Y$
    \[
      (d_2\sigma^{\mathrm r},d_0\sigma^{\mathrm r})\simeq(\id_{Z_1},ud_0),
      \qquad d_1\sigma^{\mathrm r}\simeq\id_{Z_1}.
    \]
\end{enumerate}
\emph{Strict unit data} consist of left and right data on the same endpoint diagram \label{item:arrgen-strict-unit-data-homotopies}.
\end{definition}

\begin{lemma}[Strict unit data and quasi-units]
\label{lem:arrgen-strict-unit-data}
Let $\cE$ be a small category, put $\cC=\Fun(\cE,\Spa)$, and let $(Y,\pi,u)$ be a strict unit endpoint diagram on $Z\colon\Delta_{\inj}^{\op}\times\cE\to\sSet$ (\lk{definition.14.4.6}{Definition\nobreakspace 14.4.6\null }).
There are homotopies $h_\epsilon\colon\abs{d_\epsilon u}\simeq\id_{\abs{Z_0}}$, for $\epsilon\in\{0,1\}$, equipped with identifications of $\abs{\pi}h_\epsilon$ with the constant homotopy, and the space of these choices is contractible.
Write $\eta=(\abs u,h_0,h_1)$. Then:
\begin{enumerate}[label=\textup{(\roman*)}]
  \item\ilb{item:arrgen-strict-unit-data-induce-quasi-units}
    Left data give the left unit law for $\eta$, and right data give the right unit law. Two-sided data make $\eta$ a quasi-unit.
  \item\ilb{item:arrgen-strict-unit-data-compatible-transformations-preserve-quasi-units}
    Given two-sided strict unit data on $Z$, strict unit data $(Y',\pi',u',\sigma^{\mathrm l\prime},\sigma^{\mathrm r\prime})$ on $Z'$, and natural transformations $f\colon Z\to Z'$ and $g\colon Y\to Y'$ satisfying $\pi'f_0=g\pi$ and $f_1u=u'f_0$, the induced map $\abs{f}\colon\abs{Z}\to\abs{Z'}$ in $\Cat_{\mathrm{nu}}(\cC)$ is quasi-unital.
  \item\ilb{item:arrgen-strict-unit-data-right-quasi-unital}
    If $\abs{Z}$ is quasi-unital, then strict right unit data make $\eta$ a quasi-unit.
\end{enumerate}
\end{lemma}
\begin{proof}[prf:arrgen-strict-unit-data]
In $\cC$, $\abs{\pi}$ is an equivalence because $\pi$ is an objectwise weak equivalence. Postcomposition therefore gives $\Map_{\cC}(\abs{Z_0},\abs{Z_0})\xrightarrow{\simeq}\Map_{\cC}(\abs{Z_0},\abs{Y})$.
The strict identities $\pi d_\epsilon u=\pi=\pi\circ\id_{Z_0}$ therefore supply $h_\epsilon\colon\abs{d_\epsilon u}\simeq\id_{\abs{Z_0}}$ with an identification of $\abs{\pi}h_\epsilon$ with the constant homotopy, uniquely up to contractible choice.

\emph{Assertion~\lk{section*.1683}{\textup{{\textup  {(i)}}\null }}.}
Postcomposing with $\abs{\pi}\times\abs{\pi}$ induces an equivalence $\cC_{/(\abs{Z_0}\times\abs{Z_0})}\xrightarrow{\simeq}\cC_{/(\abs{Y}\times\abs{Y})}$.
The cospan equivalence $(\id,\abs{\pi},\id)$ induces $e\colon\abs{Z_1}\times_{\abs{Z_0}}\abs{Z_1}\xrightarrow{\simeq}\abs{Z_1}\times_{\abs{Y}}\abs{Z_1}$ in $\cC_{/(\abs{Y}\times\abs{Y})}$, and the canonical map $\kappa\colon\abs{Z_1\times_Y Z_1}\to\abs{Z_1}\times_{\abs{Y}}\abs{Z_1}$ lies over $\abs{Y}\times\abs{Y}$.
Put $\mu=\abs{u}\times_{\abs{Z_0}}\id_{\abs{Z_1}}\colon\abs{Z_1}\to\abs{Z_1}\times_{\abs{Z_0}}\abs{Z_1}$ (using $h_0 d_1$) over $\abs{Z_0}\times\abs{Z_0}$ (using $h_1 d_1$) and $\mathrm{Seg}=(\abs{d_2},\abs{d_0})\colon\abs{Z_2}\xrightarrow{\simeq}\abs{Z_1}\times_{\abs{Z_0}}\abs{Z_1}$.
The homotopy $(d_2\sigma^{\mathrm l},d_0\sigma^{\mathrm l})\simeq(ud_1,\id_{Z_1})$ over $Y\times Y$ places $\abs{\sigma^{\mathrm l}}$ in $\cC_{/(\abs{Y}\times\abs{Y})}$ and yields a commutative diagram in $\cC_{/(\abs{Y}\times\abs{Y})}$:
\[
  \dg{150}{240.58606pt}{31.43295pt}{29.84714pt}
\]
By constancy of $\abs{\pi}h_\epsilon$, the bottom composite equals $e\mu$, so $e\circ\mathrm{Seg}\circ\abs{\sigma^{\mathrm l}}\simeq e\mu$.
Inverting $e$ and $\mathrm{Seg}$ gives $\mathrm{Seg}^{-1}\mu\simeq\abs{\sigma^{\mathrm l}}$, and hence $\abs{d_1}\mathrm{Seg}^{-1}\mu\simeq\abs{d_1\sigma^{\mathrm l}}\simeq\id_{\abs{Z_1}}$ in $\cC_{/(\abs{Y}\times\abs{Y})}$.
Reflecting along $\cC_{/(\abs{Z_0}\times\abs{Z_0})}\xrightarrow{\simeq}\cC_{/(\abs{Y}\times\abs{Y})}$ proves the left unit law.
Using $\sigma^{\mathrm r}$ and the right Segal pair $\id_{\abs{Z_1}}\times_{\abs{Z_0}}\abs{u}$ instead gives the right unit law by the same square with the factors exchanged, establishing~\lk{section*.1683}{\textup{{\textup  {(i)}}\null }} \cite[{Definition~4.7 and Remark~4.8}]{Hau21}.

\emph{Assertion~\lk{section*.1684}{\textup{{\textup  {(ii)}}\null }}.}
Let $T\in\Fun(\Delta^2,\cC)$ be the $2$-simplex $\abs{Z_0}\xrightarrow{\abs{u}}\abs{Z_1}\xrightarrow{(\abs{d_1},\abs{d_0})}\abs{Z_0}\times\abs{Z_0}$ with $2$-cell $(h_1,h_0)$ and long edge $\Delta_{\abs{Z_0}}$, and let $T^Y$ be the strict $2$-simplex $\abs{Z_0}\xrightarrow{\abs{u}}\abs{Z_1}\xrightarrow{(\abs{\partial_1},\abs{\partial_0})}\abs{Y}\times\abs{Y}$ with long edge $(\abs{\pi},\abs{\pi})$.
Constancy of $(\abs{\pi}\times\abs{\pi})(h_1,h_0)$ makes the horizontal arrows equivalences in $\Fun(\Delta^2,\cC)$ in the square
\[
  \dg{151}{156.59167pt}{28.1435pt}{26.20998pt}
\]
supplying the dashed morphism $T\to T'$ exhibiting $\abs{f}$ as quasi-unital \cite[{Definition~4.10}]{Hau21}.

\emph{Assertion~\lk{section*.1685}{\textup{{\textup  {(iii)}}\null }}.}
Choose a unital extension of $\abs{Z}$ (\lk{section*.3096}{Proposition\nobreakspace A.4.2\null \nobreakspace\textup{{\textup  {(i)}}\null }}) with unit $s_0$.
In the endpoint slice, the degeneracy of $\eta$ inserting the identity at its source identifies the composite of $s_0$ followed by $\eta$ with $\eta$.
The right unit law applied to $s_0$ identifies that same composite with $s_0$.
Thus $\eta\simeq s_0$ in the endpoint slice, so $\eta$ is a quasi-unit.
\end{proof}

\begin{corollary}[Category objects equivalent to constant diagrams]
\label{cor:arrgen-constant-quasi-unital}
A non-unital category object in $\Fun(\cE,\Spa)$ equivalent to a constant one is quasi-unital.
\end{corollary}
\begin{proof}[prf:arrgen-constant-quasi-unital]
The constant non-unital object extends to the constant simplicial object, so it is quasi-unital (\lk{section*.3096}{Proposition\nobreakspace A.4.2\null \nobreakspace\textup{{\textup  {(i)}}\null }}).
Quasi-unitality is invariant under equivalence (\lk{lemma.14.2.6}{Lemma\nobreakspace 14.2.6\null }).
\end{proof}

\begin{lemma}[Iterated quasi-unital Segal extension]
\label{lem:arrgen-iterated-extension}
Let $\cE$ be a small category, let $n\geq1$, and let $Z\colon(\Delta_{\inj}^{\op})^n\times\cE\to\sSet$ take values in Kan complexes such that:
\begin{enumerate}[label=\textup{(\arabic*)}]
  \item\ilb{item:arrgen-iterated-extension-non-unital-category-structure-spatial-direction}
    for every $1\leq i\leq n$ and every object of $(\Delta_{\inj}^{\op})^n_{\hat i}\times\cE$ (\lk{notation.14.2.4}{Notation\nobreakspace 14.2.4\null }), the restriction of $\abs{Z}$ to direction $i$ is a non-unital category object in $\Spa$;
  \item\ilb{item:arrgen-iterated-extension-strict-unit-data-spatial-direction}
    each spatial direction $1\leq i\leq n$ carries strict unit data $(Y^{(i)},\pi^{(i)},u_i,\sigma^{\mathrm l}_i,\sigma^{\mathrm r}_i)$ as in \lk{definition.14.4.6}{Definition\nobreakspace 14.4.6\null } over the index category $(\Delta_{\inj}^{\op})^n_{\hat i}\times\cE$;
  \item\ilb{item:arrgen-iterated-extension-commutation-units-distinct-directions}
    for every $i\neq\ell$, there is a natural map $\bar u_i\colon Y^{(\ell)}|_{m_i=0}\to Y^{(\ell)}|_{m_i=1}$ satisfying $\pi^{(\ell)}u_i=\bar u_i\pi^{(\ell)}$ and $u_\ell u_i=u_i u_\ell$.
\end{enumerate}
Then:
\begin{enumerate}[label=\textup{(\roman*)}]
  \item\ilb{item:arrgen-iterated-extension-existence}
    there exists a functor $X\colon(\Delta^{\op})^n\times\cE\to\Spa$ that is Segal in every spatial direction together with an equivalence $\psi\colon\abs{Z}\xrightarrow{\simeq}X|_{(\Delta_{\inj}^{\op})^n\times\cE}$, unique up to a contractible space of pairs $(X,\psi)$;
  \item\ilb{item:arrgen-iterated-extension-degeneracies}
    under $\psi$, for every $1\leq i\leq n$, the degeneracy $s_0\colon X|_{m_i=0}\to X|_{m_i=1}$ is equivalent to $\abs{u_i}$;
  \item\ilb{item:arrgen-iterated-extension-morphisms}
    Let $Z'$ be a second diagram that satisfies the hypotheses with primed data, and let $(X',\psi')$ be its extension.
    Every natural transformation $f\colon Z\to Z'$ accompanied by natural maps $g^{(i)}\colon Y^{(i)}\to Y'^{(i)}$ satisfying $\pi'^{(i)}f=g^{(i)}\pi^{(i)}$ and $fu_i=u'_if$ for all $1\leq i\leq n$ extends $\abs{f}$ to $X\to X'$ uniquely up to contractible choice.
\end{enumerate}
\end{lemma}
\begin{proof}[prf:arrgen-iterated-extension]
Put $\cC=\Fun(\cE,\Spa)$.
For each $0\leq s\leq n$, $\Cat_{\mathrm{qu}}^s(\cC)\simeq\Cat^s(\cC)$ (\lk{section*.3097}{Proposition\nobreakspace A.4.2\null \nobreakspace\textup{{\textup  {(ii)}}\null }}) has pointwise finite limits, and $\Cat_{\mathrm{qu}}^s(\cC)$ is a replete subcategory of $\Cat_{\mathrm{nu}}^s(\cC)$ (\lk{section*.1639}{Lemma\nobreakspace 14.2.6\null \nobreakspace\textup{{\textup  {(iii)}}\null }}).
Its inclusion into $\Cat_{\mathrm{nu}}^s(\cC)$ preserves finite limits and is a monomorphism in $\CatInf$ (\lk{section*.1641}{Lemma\nobreakspace 14.2.7\null \nobreakspace\textup{{\textup  {(i)}}\null }}).
Hence it is $(-1)$-truncated on mapping spaces, and every diagram in $\Cat_{\mathrm{nu}}^s(\cC)$ whose vertices and $1$-simplices lie in $\Cat_{\mathrm{qu}}^s(\cC)$ lifts uniquely up to contractible choice to $\Cat_{\mathrm{qu}}^s(\cC)$.

We verify by induction on $s=0,\ldots,n$ that for every suffix $\mathbf m''=(m_{s+1},\ldots,m_n)\in(\Delta_{\inj}^{\op})^{n-s}$, the slice $\abs{Z(-,\mathbf m'')}$ lies in $\Cat_{\mathrm{qu}}^s(\cC)$, and every injective operator in directions $>s$, every $\abs{u_i}$ ($i>s$), and every slice $\abs{f(-,\mathbf m'')}$ of a unit-compatible morphism lies in $\Cat_{\mathrm{qu}}^s(\cC)$.
The case $s=0$ is tautological.
For $1\leq s\leq n$, the induction hypothesis gives a functor $\abs{Z(-,\bullet,\mathbf m'')}\colon\Delta_{\inj}^{\op}\to\Cat_{\mathrm{qu}}^{s-1}(\cC)$, which lies in $\Cat_{\mathrm{nu}}(\Cat_{\mathrm{qu}}^{s-1}(\cC))$ by \lk{section*.1688}{\textup{{\textup  {(1)}}\null }}.
By \lk{section*.1689}{\textup{{\textup  {(2)}}\null }} and \lk{section*.1683}{Lemma\nobreakspace 14.4.7\null \nobreakspace\textup{{\textup  {(i)}}\null }}, $\abs{u_s}$ is a direction-$s$ quasi-unit in $\Fun((\Delta_{\inj}^{\op})^{s-1},\cC)$.
Since $\abs{u_s}$, all face maps, the Segal equivalences, and their inverses lie in the replete subcategory $\Cat_{\mathrm{qu}}^{s-1}(\cC)$, its endpoint and unit-law diagrams lift uniquely to $\Cat_{\mathrm{qu}}^{s-1}(\cC)$, placing $\abs{Z(-,\bullet,\mathbf m'')}\in\Cat_{\mathrm{qu}}^s(\cC)$.
Likewise, consider an injective operator in a direction $>s$, a map $\abs{u_i}$ with $i>s$, or a slice of $\abs{f}$.
By the induction hypothesis, its components at all $[m_s]$ lie in $\Cat_{\mathrm{qu}}^{s-1}(\cC)$, so it is a transformation of $\Delta_{\inj}^{\op}$-diagrams in this category.
It is direction-$s$ quasi-unital in $\Fun((\Delta_{\inj}^{\op})^{s-1},\cC)$ by \lk{section*.1684}{Lemma\nobreakspace 14.4.7\null \nobreakspace\textup{{\textup  {(ii)}}\null }} (via strict naturality of $(Y^{(s)},\pi^{(s)},u_s)$, \lk{section*.1690}{\textup{{\textup  {(3)}}\null }}, or unit-compatibility of $f$).
Because its vertices, edges, and defining finite-limit objects all belong to $\Cat_{\mathrm{qu}}^{s-1}(\cC)$, the quasi-unitality witness diagram of \cite[{Definition~4.10}]{Hau21} lifts uniquely to $\Cat_{\mathrm{qu}}^{s-1}(\cC)$, proving direction-$s$ quasi-unitality there.

At $s=n$, we obtain $\abs{Z}\in\Cat_{\mathrm{qu}}^n(\cC)$ and $\abs{f}$ in $\Cat_{\mathrm{qu}}^n(\cC)$.
Applying the equivalence $\Cat^n(\cC)\xrightarrow{\simeq}\Cat_{\mathrm{qu}}^n(\cC)$ of \lk{section*.3097}{Proposition\nobreakspace A.4.2\null \nobreakspace\textup{{\textup  {(ii)}}\null }} yields~\lk{section*.1691}{\textup{{\textup  {(i)}}\null }} and~\lk{section*.1693}{\textup{{\textup  {(iii)}}\null }}, and \lk{section*.1637}{Lemma\nobreakspace 14.2.6\null \nobreakspace\textup{{\textup  {(i)}}\null }} identifies $s_0$ in direction $i$ with $\abs{u_i}$, proving~\lk{section*.1692}{\textup{{\textup  {(ii)}}\null }}.
\end{proof}

\begin{convention}[Unit-data margin]
\label{conv:arrgen-unit-margin}
Fix a constant $\varepsilon\in(0,1/2)$ once for the chapter, independent of $n$ and $i$.
\end{convention}

\begin{definition}[Zero-index moving arrays]
\label{def:arrgen-zero-index-arrays}
Let $n\geq1$, $k\geq0$, $0\leq r\leq n$, and $1\leq i\leq n$, and write $Z_c=\Mov^{\geq\bullet}_{n,\bullet}|_{m_i=c}$ (\lk{definition.14.4.2}{Definition\nobreakspace 14.4.2\null }).
For every $m\in(\Delta_{\inj}^{\op})^n$ with $m_i=0$ and every $p\geq0$, let $Y^{\geq r,(i)}_{n,k}(m)_p$ be the set of pairs $((a_\ell)_{\ell\neq i},(F_\tau))$ consisting of moving grid lists $a_\ell\in(\operatorname{List}_{m_\ell})_p$ for $\ell\neq i$ and a compatible family of substratifications $F_\tau$ on the carriers $\angles{\tau}$ indexed by the cells $\tau^0$ of $\operatorname{Box}(m)$ with coordinate $i$ deleted, such that attaching the constant point $a_{i,0}=0$ (equivalently, every constant point $a_{i,0}\in[0,1]$) in coordinate $i$ produces an element of $\Mov^{\geq r}_{n,k}(m)_p$.
Write $\pi^{(i)}\colon Z_0\to Y^{(i)}$ for the forgetful map discarding the $i$th grid coordinate $a_{i,0}$ from each pair $(a,E)\in(Z_0)_p$.
\end{definition}

\begin{construction}[Facet products on moving arrays]
\label{con:arrgen-facet-products}
In the setting of \lk{definition.14.4.11}{Definition\nobreakspace 14.4.11\null }, fix $m_\ell\geq0$ for $\ell\neq i$ and an output length $m_i\geq0$.
Let $p\geq0$, $F\in Y^{\geq r,(i)}_{n,k}(m_{<i},0,m_{>i})_p$, and $g=(g_0<\cdots<g_{m_i})\in(\operatorname{List}_{m_i})_p$.
Define the cell family $F\times_i g$ with $i$th moving grid $g$, the moving grids of $F$ in directions $\ell\neq i$, cell $F_\tau$ on $\{g_j\}\times\tau$ for $0\leq j\leq m_i$, and the product of $F_\tau$ with $[g_{j-1},g_j]_{\mathrm{st}}$ in coordinate $i$ on $[g_{j-1},g_j]\times\tau$ for $1\leq j\leq m_i$.
For $m_i=1$ and PL functions $0\leq c<d\leq1$ on $\Delta^p$, write $F\times_i[c,d]=F\times_i(c<d)$, and define
\[
  u_i(a_{i,0},F)=F\times_i[0,1].
\]
\end{construction}

\begin{construction}[Transports and two-slab arrays]
\label{con:arrgen-two-slab-arrays}
In the setting of \lk{definition.14.4.11}{Definition\nobreakspace 14.4.11\null } with $\varepsilon\in(0,1/2)$ as in \lk{convention.14.4.10}{Convention\nobreakspace 14.4.10\null }, let $p\geq0$ and let $E\in(Z_1)_p$ have $i$th grid $a<b$.
Put $F=\pi^{(i)}d_1 E$ and $F'=\pi^{(i)}d_0 E$ in $(Y^{(i)})_p$.
For every $s\in[0,1]$, define strictly increasing PL maps $\rho_s,\lambda_s\colon[0,1]\to[0,1]$ onto their images, with inverses $\rho_s^{-1}$ and $\lambda_s^{-1}$ on those images, by
\begin{equations*}[rL1rL]
  \rho_s(x)      &= \max\bigl\{x,\tfrac{1+x}{2}-(1-s)\bigr\}, &
  \lambda_s(x)   &= \min\bigl\{x,\tfrac{x}{2}+1-s\bigr\}, \\
  \rho_s^{-1}(y) &= \min\{y,2y+1-2s\}, &
  \lambda_s^{-1}(y) &= \max\{y,2(y-1+s)\}.
\end{equations*}
Set $\rho=\rho_1$ and $\lambda=\lambda_1$, so that $\rho_0=\lambda_0=\id$, $\rho(x)=(1+x)/2$, and $\lambda(x)=x/2$.
For every PL function $s\colon\Delta^p\to[0,1]$, applying $\tau\in\{\rho_s,\lambda_s\}$ fibrewise over $\Delta^p$ transports $E$ in coordinate $i$ to $\tau_*E$.
Define the two-slab arrays
\begin{equations*}[rL1l]
  \sigma^{\mathrm l}_i(E) &= \bigl(F\times_i[\varepsilon,\rho(a)],\;\rho_*E\bigr)
  & \text{on the $i$th grid }\varepsilon<\rho(a)<\rho(b),\\
  \sigma^{\mathrm r}_i(E) &= \bigl(\lambda_*E,\;F'\times_i[\lambda(b),1-\varepsilon]\bigr)
  & \text{on the $i$th grid }\lambda(a)<\lambda(b)<1-\varepsilon.
\end{equations*}
Replace the outer marks $\varepsilon$ and $1-\varepsilon$ of these arrays by $0$ and $1$, and let $U$ on $0<\rho(b)$ and $U'$ on $\lambda(a)<1$ be the moving inner faces $d_1$ of the resulting arrays (\lk{section*.1677}{Construction\nobreakspace 14.4.4\null \nobreakspace\textup{{\textup  {(2)}}\null }}).
In the notation of facet gluing,
\begin{equations*}[rL]
  U  &= (F\times_i[0,\rho(a)])\cup_i\rho_*E, \\
  U' &= \lambda_*E\cup_i(F'\times_i[\lambda(b),1]).
\end{equations*}
\end{construction}

\begin{construction}[Unit homotopies on moving arrays]
\label{con:arrgen-unit-homotopies}
In the setting of \lk{construction.14.4.13}{Construction\nobreakspace 14.4.13\null }, for every PL function $s\colon\Delta^p\to[0,1]$, set
\[
  c_s=\min\bigl\{\max\{s,\varepsilon\},\rho(a)\bigr\},
  \qquad
  d_s=\max\bigl\{\min\{1-s,1-\varepsilon\},\lambda(b)\bigr\}.
\]
Using the face-refined slab restriction of \lk{notation.14.3.4}{Notation\nobreakspace 14.3.4\null }, define the families
\begin{equations*}[rL1rL]
  V_s^L(E) &= U\|_{[c_s,\rho(b)]_i}, &
  V_s^R(E) &= U'\|_{[\lambda(a),d_s]_i}, \\
  T_s^L(E) &= (\rho_{1-s})_*E, &
  T_s^R(E) &= (\lambda_{1-s})_*E,
\end{equations*}
and the pairs
\begin{equations*}[rL]
  H_s^L(E) &= \bigl(F\times_i[(1-s)\varepsilon,\max\{\rho(a),s\}],\;(\rho_{1-s})_*E\bigr), \\
  H_s^R(E) &= \bigl((\lambda_{1-s})_*E,\;F'\times_i[\min\{\lambda(b),1-s\},1-(1-s)\varepsilon]\bigr).
\end{equations*}
For every monotone $\theta\colon[p]\to[1]$, setting $s=\abs{\theta}\colon\Delta^p\to[0,1]$ defines families $V^L,V^R,T^L,T^R$ and pairs $H^L,H^R$ indexed by $(Z_1\times\Delta^1)_p$.
On $\operatorname{List}_\bullet$ (\lk{definition.14.4.1}{Definition\nobreakspace 14.4.1\null }), set
\[
  u(a_0)=(0<1),
  \qquad
  \sigma^{\mathrm l}(a<b)=(\varepsilon<\rho(a)<\rho(b)),
  \qquad
  \sigma^{\mathrm r}(a<b)=(\lambda(a)<\lambda(b)<1-\varepsilon),
\]
and let the corresponding homotopies on $\operatorname{List}_\bullet$ be the $i$th moving grids of $H^L,H^R,V^L,V^R,T^L,T^R$.
By \lk{proposition.14.4.18}{Proposition\nobreakspace 14.4.18\null }, these families are natural simplicial homotopies with the endpoints displayed in \lk{section*.1700}{Proposition\nobreakspace 14.4.18\null \nobreakspace\textup{{\textup  {(i)}}\null }}.
\end{construction}

\begin{notation}[Charted arrays and standard-chart transport]
\label{not:arrgen-charted-arrays}
Let $n\geq1$, $k\geq0$, $0\leq r\leq n$, and $m=(m_1,\ldots,m_n)\in(\Delta_{\inj}^{\op})^n$.
Write $\widetilde{\Mov}^{\geq r}_{n,k}(m)\in\sSet$ for the simplicial set of pairs $((a,E),\phi)$ with $(a,E)\in\Mov^{\geq r}_{n,k}(m)$ and $\phi\in\prod_{i=1}^n\Chart_{m_i}$ a chart tuple of $a$ (\lk{definition.14.4.1}{Definition\nobreakspace 14.4.1\null }, \lk{definition.14.4.2}{Definition\nobreakspace 14.4.2\null }).
Write $\sigma=(\sigma_1,\ldots,\sigma_n)\in\prod_{i=1}^n(\Chart_{m_i})_0$ for the \emph{standard chart tuple}, defined by $\sigma_i(y)=y/m_i$ on $[0,m_i]$ when $m_i\geq1$ and $\sigma_i=0$ when $m_i=0$.
Pushing forward along $\sigma$ defines the \emph{standard-chart transport} map
\[
  \sigma_*\colon\Grid^{\geq r}_{n,k}(m)\longrightarrow\Mov^{\geq r}_{n,k}(m).
\]
\end{notation}

\begin{proposition}[Charted arrays and Kan fibrancy]
\label{prop:arrgen-moving-arrays-kan}
Fix $n\geq1$, $k\geq0$, $0\leq r\leq n$, and $m=(m_1,\ldots,m_n)\in(\Delta_{\inj}^{\op})^n$.
\begin{enumerate}[label=\textup{(\roman*)}]
  \item\ilb{item:arrgen-moving-arrays-kan-charted}
    The map $((a,E),\phi)\mapsto(\phi^*E,\phi)$ is an isomorphism
    \[
      \widetilde{\Mov}^{\geq r}_{n,k}(m)\xrightarrow{\;\cong\;}\Grid^{\geq r}_{n,k}(m)\times\prod_{i=1}^n\Chart_{m_i},
    \]
    and forgetting $\phi$ is a trivial Kan fibration $\widetilde{\Mov}^{\geq r}_{n,k}(m)\to\Mov^{\geq r}_{n,k}(m)$ between Kan complexes (\lk{notation.14.4.15}{Notation\nobreakspace 14.4.15\null }).
  \item\ilb{item:arrgen-moving-arrays-kan-standard-chart}
    Standard-chart transport $\sigma_*\colon\Grid^{\geq r}_{n,k}(m)\to\Mov^{\geq r}_{n,k}(m)$ is a weak equivalence; at $m=1^n$, under \lk{lemma.14.3.13}{Lemma\nobreakspace 14.3.13\null }, it gives a weak equivalence $\sigma_*\colon\Norm^{\geq r}_{n,k}\xrightarrow{\simeq}\Mov^{\geq r}_{n,k}(1^n)$.
  \item\ilb{item:arrgen-moving-arrays-kan-zero-splitting}
    For every $1\leq i\leq n$ with $m_i=0$, there is a natural isomorphism
    \[
      \Mov^{\geq r}_{n,k}(m)\cong\operatorname{List}_0\times Y^{\geq r,(i)}_{n,k}(m)
    \]
    under which $\pi^{(i)}\colon\Mov^{\geq r}_{n,k}|_{m_i=0}\to Y^{\geq r,(i)}_{n,k}$ (\lk{definition.14.4.11}{Definition\nobreakspace 14.4.11\null }) is a natural trivial Kan fibration.
\end{enumerate}
\end{proposition}
\begin{proof}[prf:arrgen-moving-arrays-kan]
\emph{Assertion~\lk{section*.1695}{\textup{{\textup  {(i)}}\null }}.}
By \lk{definition.14.4.2}{Definition\nobreakspace 14.4.2\null } and \lk{lemma.14.4.3}{Lemma\nobreakspace 14.4.3\null }\lk{section*.1672}{\textup{{\textup  {(i)}}\null }}--\lk{section*.1673}{\textup{{\textup  {(ii)}}\null }}, sending $((a,E),\phi)$ to $(\phi^*E,\phi)$ is an isomorphism $\widetilde{\Mov}^{\geq r}_{n,k}(m)\cong\Grid^{\geq r}_{n,k}(m)\times\prod_{i=1}^n\Chart_{m_i}$.
Forgetting $\phi$ is the pullback of $\prod_{i=1}^n\Chart_{m_i}\to\prod_{i=1}^n\operatorname{List}_{m_i}$ along the grid projection, hence a trivial Kan fibration by \lk{section*.1674}{Lemma\nobreakspace 14.4.3\null \nobreakspace\textup{{\textup  {(iii)}}\null }}.
Because $\Grid^{\geq r}_{n,k}(m)$ is a Kan complex (\lk{section*.1666}{Lemma\nobreakspace 14.3.14\null \nobreakspace\textup{{\textup  {(i)}}\null }}) and each $\Chart_{m_i}$ is a Kan complex, both $\widetilde{\Mov}^{\geq r}_{n,k}(m)$ and $\Mov^{\geq r}_{n,k}(m)$ are Kan complexes.

\emph{Assertion~\lk{section*.1696}{\textup{{\textup  {(ii)}}\null }}.}
Standard-chart transport factors as the inclusion $\Grid^{\geq r}_{n,k}(m)\times\{\sigma\}\hookrightarrow\Grid^{\geq r}_{n,k}(m)\times\prod_{i=1}^n\Chart_{m_i}\cong\widetilde{\Mov}^{\geq r}_{n,k}(m)$ followed by the forgetful trivial Kan fibration.
Since each $\Chart_{m_i}$ is contractible (\lk{section*.1674}{Lemma\nobreakspace 14.4.3\null \nobreakspace\textup{{\textup  {(iii)}}\null }}), $\sigma_*$ is a weak equivalence.
At $m=1^n$, $\Grid^{\geq r}_{n,k}(1^n)\cong\Norm^{\geq r}_{n,k}$ by \lk{lemma.14.3.13}{Lemma\nobreakspace 14.3.13\null }.

\emph{Assertion~\lk{section*.1697}{\textup{{\textup  {(iii)}}\null }}.}
When $m_i=0$, every moving cell fixes $x_i=a_{i,0}$ and for every chart tuple $\phi$ the pullback $\phi^*E$ does not depend on $a_{i,0}$.
Hence $(a,E)\mapsto(a_{i,0},\pi^{(i)}(a,E))$ is a natural isomorphism $\Mov^{\geq r}_{n,k}(m)\cong\operatorname{List}_0\times Y^{\geq r,(i)}_{n,k}(m)$ identifying $\pi^{(i)}$ with the projection $\operatorname{List}_0\times Y^{\geq r,(i)}_{n,k}(m)\to Y^{\geq r,(i)}_{n,k}(m)$, which is a trivial Kan fibration by \lk{section*.1674}{Lemma\nobreakspace 14.4.3\null \nobreakspace\textup{{\textup  {(iii)}}\null }}.
\end{proof}

\begin{proposition}[Moving normal arrays are spatial non-unital category objects]
\label{prop:arrgen-moving-arrays-segal}
Fix $n\geq1$, $k\geq0$, $0\leq r\leq n$, and $1\leq i\leq n$.
For every $m\in(\Delta_{\inj}^{\op})^n$ with $m_i\geq2$ (allowing zero entries in directions $\ell\neq i$), the direction-$i$ spine map makes $\abs{\Mov^{\geq\bullet}_{n,\bullet}}$ a non-unital category object in direction $i$ across all remaining indices in $(\Delta_{\inj}^{\op})^n_{\hat i}\times\Delta^{\op}\times[n]^{\op}$.
\end{proposition}
\begin{proof}[prf:arrgen-moving-arrays-segal]
Let $\mathrm{Sp}_{m_i}$ be the poset of consecutive subsets $\{j\}$ ($0\leq j\leq m_i$) and $\{j-1,j\}$ ($1\leq j\leq m_i$) of $[m_i]$.
Restricting and translating $\phi_i$ makes the isomorphism $\widetilde{\Mov}^{\geq r}_{n,k}(m)\cong\Grid^{\geq r}_{n,k}(m)\times\prod_{\ell=1}^n\Chart_{m_\ell}$ of \lk{section*.1695}{Proposition\nobreakspace 14.4.16\null \nobreakspace\textup{{\textup  {(i)}}\null }} natural over $\mathrm{Sp}_{m_i}^{\op}$.
Because $\Grid^{\geq r}_{n,k}(m)$ is the strict limit of its consecutive $i$-slabs along face-closed restriction Kan fibrations (\lk{section*.1667}{Lemma\nobreakspace 14.3.14\null \nobreakspace\textup{{\textup  {(ii)}}\null }}), this iterated pullback computes the homotopy limit (\lk{proposition.13.1.1}{Proposition\nobreakspace 13.1.1\null }).
Since each $\Chart_{m_\ell}$ is contractible (\lk{section*.1674}{Lemma\nobreakspace 14.4.3\null \nobreakspace\textup{{\textup  {(iii)}}\null }}), two-out-of-three along the forgetful trivial Kan fibrations $\widetilde{\Mov}^{\geq r}_{n,k}\to\Mov^{\geq r}_{n,k}$ (\lk{section*.1695}{Proposition\nobreakspace 14.4.16\null \nobreakspace\textup{{\textup  {(i)}}\null }}) shows that the direction-$i$ spine map on $\abs{\Mov^{\geq r}_{n,k}}$ is an equivalence.
\end{proof}

\begin{proposition}[Moving normal arrays are quasi-unital category objects]
\label{prop:arrgen-strict-charts-quasiunits}
Fix $n\geq1$, $k\geq0$, $0\leq r\leq n$, and $1\leq i\leq n$, with the data of \lk{definition.14.4.11}{Definition\nobreakspace 14.4.11\null }--\lk{construction.14.4.14}{Construction\nobreakspace 14.4.14\null }.
\begin{enumerate}[label=\textup{(\roman*)}]
  \item\ilb{item:arrgen-strict-charts-quasiunits-endpoints}
    The arrays of \lk{construction.14.4.12}{Construction\nobreakspace 14.4.12\null }--\lk{construction.14.4.14}{Construction\nobreakspace 14.4.14\null }, including both components of $H_s^L$ and $H_s^R$, belong to $\Mov^{\geq r}_{n,k}$ and are natural in $(\Delta_{\inj}^{\op})^n_{\hat i}\times\Delta^{\op}\times[n]^{\op}$.
    For $A\in\{L,R\}$, they define natural simplicial homotopies
    \[
      H^A\colon Z_1\times\Delta^1\longrightarrow Z_1\times_{Y^{(i)}}Z_1,
      \qquad
      V^A,T^A\colon Z_1\times\Delta^1\longrightarrow Z_1
    \]
    over $Y^{(i)}\times Y^{(i)}$, with the structure maps of \lk{section*.1679}{Definition\nobreakspace 14.4.6\null \nobreakspace\textup{{\textup  {(1)}}\null }}.
    The corresponding homotopies of lists lie over $\Delta^0$ and take values in $\operatorname{List}_1\times\operatorname{List}_1$ and $\operatorname{List}_1$.
    All of them satisfy the endpoint equations (with $u$, $\sigma^{\mathrm l}$, $\sigma^{\mathrm r}$ in place of $u_i$, $\sigma^{\mathrm l}_i$, $\sigma^{\mathrm r}_i$ for lists)
    \begin{equations*}[rL1rL]
      H_0^L &= (d_2\sigma^{\mathrm l}_i,d_0\sigma^{\mathrm l}_i), & H_1^L &= (u_id_1,\id), \\
      H_0^R &= (d_2\sigma^{\mathrm r}_i,d_0\sigma^{\mathrm r}_i), & H_1^R &= (\id,u_id_0), \\
      V_0^L &= d_1\sigma^{\mathrm l}_i,          & V_1^L &= T_0^L=\rho_*,\quad T_1^L=\id, \\
      V_0^R &= d_1\sigma^{\mathrm r}_i,          & V_1^R &= T_0^R=\lambda_*,\quad T_1^R=\id.
    \end{equations*}
  \item\ilb{item:arrgen-strict-charts-quasiunits-geometric-unit-data-commuting-quasi-units}
    The tuple $(Y^{(i)},\pi^{(i)},u_i,\sigma^{\mathrm l}_i,\sigma^{\mathrm r}_i)$ on $\Mov^{\geq\bullet}_{n,\bullet}$ (and the corresponding data on $\operatorname{List}_\bullet$) forms strict unit data (\lk{definition.14.4.6}{Definition\nobreakspace 14.4.6\null }) making $u_i$ a quasi-unit in direction $i$ (\lk{lemma.14.4.7}{Lemma\nobreakspace 14.4.7\null }).
    For every $\ell\neq i$, there is an induced map $\bar u_i$ on $Y^{(\ell)}$ satisfying $\pi^{(\ell)}u_i=\bar u_i\pi^{(\ell)}$ and $u_\ell u_i=u_i u_\ell$.
\end{enumerate}
\end{proposition}
\begin{proof}[prf:arrgen-strict-charts-quasiunits]
We verify membership, naturality, and the endpoint equations in five steps.

\emph{Step~1: facet products and $u_i$ lie in $\Mov^{\geq r}_{n,k}$.}
Let $p\geq0$, let $F\in(Y^{(i)})_p$, and let $g=(g_0<\cdots<g_{m_i})\in(\operatorname{List}_{m_i})_p$.
Each cell $\tau$ of $F$ fixes a set $J'\not\ni i$, and its threshold satisfies $r_{J'\cup\{i\}}=\max\{r_{J'},(n-\abs{J'})-i'+1\}-1$, where $i'$ is the position of $i$ among $\{1,\ldots,n\}\setminus J'$ (\lk{section*.1648}{Convention\nobreakspace 14.3.3\null \nobreakspace\textup{{\textup  {(2)}}\null }}, \lk{section*.1509}{Lemma\nobreakspace 13.6.6\null \nobreakspace\textup{{\textup  {(ii)}}\null }}).
Pairing a chart of $g$ (\lk{section*.1672}{Lemma\nobreakspace 14.4.3\null \nobreakspace\textup{{\textup  {(i)}}\null }}) with a chart tuple of $F$ in directions $\ell\neq i$, \lk{section*.1652}{Lemma\nobreakspace 14.3.6\null \nobreakspace\textup{{\textup  {(ii)}}\null }} places $F\times_i g$ in $\Mov^{\geq r}_{n,k}$.
In particular, for every pair of PL functions $0\leq c<d\leq1$ on $\Delta^p$, we have $F\times_i[c,d]\in(Z_1)_p$.
Hence $u_i$ takes values in $Z_1$ and satisfies $\partial_0 u_i=\pi^{(i)}=\partial_1 u_i$.

Before treating the two-sided homotopies, reflection in coordinate $i$, $f_i(x_i)=1-x_i$, is a coordinatewise PL homeomorphism that preserves flagged-stratified interiors (\lk{proposition.13.5.3}{Proposition\nobreakspace 13.5.3\null }, \lk{section*.1477}{Lemma\nobreakspace 13.5.4\null \nobreakspace\textup{{\textup  {(ii)}}\null }}) and exchanges the $+$ and $-$ collars in coordinate $i$ (which share the threshold $r_{\{i\}}$).
Hence $f_i$ acts as an involution on $\Mov^{\geq r}_{n,k}$ reversing the order of the $i$th moving grid list: on $Z_1$, it sends $(a<b)$ to $(1-b<1-a)$ and exchanges $d_0$ with $d_1$; on $Z_2$, it exchanges $d_0$ with $d_2$ and preserves $d_1$.
On $Z_1\times_{Y^{(i)}}Z_1$, put $f_i(A,B)=(f_iB,f_iA)$, which covers the transposition of $Y^{(i)}\times Y^{(i)}$.
Substitution gives
\[
  1-\lambda_s(1-x)=\rho_s(x),
  \qquad
  1-d_s(a,b)=c_s(1-b,1-a),
\]
so conjugation by $f_i$ exchanges the left-hand constructions $(\sigma^{\mathrm l}_i,U,V_s^L,T_s^L,H_s^L)$ with the right-hand constructions $(\sigma^{\mathrm r}_i,U',V_s^R,T_s^R,H_s^R)$.
It therefore suffices to verify the left-hand statements in Steps~2--5; each right-hand statement follows by conjugating by $f_i$.

\emph{Step~2: $T_s^L$, $T_s^R$, $\sigma^{\mathrm l}_i$, $\sigma^{\mathrm r}_i$, $U$, $U'$, and both components of $H_s^L$ and $H_s^R$ lie in $\Mov^{\geq r}_{n,k}$.}
Fix $p\geq0$, $E\in(Z_1)_p$ with $i$th grid $a<b$, a chart tuple $\phi=(\phi_1,\ldots,\phi_n)$ of $E$ (\lk{definition.14.4.2}{Definition\nobreakspace 14.4.2\null }), and a PL function $s\colon\Delta^p\to[0,1]$.
Since $0\leq a<b\leq1$ and $\varepsilon\in(0,1/2)$, we have
\[
  0<\varepsilon<\tfrac{1}{2}\leq\rho(a)<\rho(b)\leq1.
\]
The functions $c_s$, $(1-s)\varepsilon$, and $\max\{\rho(a),s\}$ are PL on $\Delta^p$ as finite maxima, minima, and affine combinations of PL functions (\lk{proposition.A.11.2}{Proposition\nobreakspace A.11.2\null }), and satisfy
\begin{equations*}[rL]
  0<\varepsilon                &\leq c_s\leq\rho(a)<\rho(b)\leq1, \\
  0\leq(1-s)\varepsilon        &\leq\varepsilon<\rho(a)\leq\max\{\rho(a),s\}\leq1.
\end{equations*}
The fibrewise map $(x,q)\mapsto(\rho_{1-s(q)}(x),q)$ is jointly PL with jointly PL inverse on its image (\lk{proposition.A.11.2}{Proposition\nobreakspace A.11.2\null }).
Hence $T_s^L(E)=(\rho_{1-s})_*E$ lies in $(Z_1)_p$ with chart $\rho_{1-s}\circ\phi_i$ in coordinate $i$ (\lk{definition.14.4.2}{Definition\nobreakspace 14.4.2\null }, \lk{section*.1381}{Lemma\nobreakspace 13.3.3\null \nobreakspace\textup{{\textup  {(i)}}\null }}) and endpoint faces $(F,F')$ in $(Y^{(i)}\times Y^{(i)})_p$.
Gluing a chart of $(\varepsilon<\rho(a))$ (\lk{section*.1672}{Lemma\nobreakspace 14.4.3\null \nobreakspace\textup{{\textup  {(i)}}\null }}) on $[0,1]\times\Delta^p$ with $(y,q)\mapsto\rho(\phi_i(y-1,q))$ on $[1,2]\times\Delta^p$ (\lk{proposition.A.11.2}{Proposition\nobreakspace A.11.2\null }) places $\sigma^{\mathrm l}_i(E)$ in $(Z_2)_p$.
Replacing $\varepsilon$ by $0$ places the two-slab array $\widetilde\sigma^{\mathrm l}_i(E)=(F\times_i[0,\rho(a)],\rho_*E)$ on $0<\rho(a)<\rho(b)$ in $(Z_2)_p$.
Therefore $U=d_1\widetilde\sigma^{\mathrm l}_i(E)$ lies in $(Z_1)_p$ (\lk{lemma.14.4.5}{Lemma\nobreakspace 14.4.5\null }).
In $H_s^L(E)$, the first slab lies in $(Z_1)_p$ by Step~1 with endpoint faces $(F,F)$, and the second lies in $(Z_1)_p$ with endpoint faces $(F,F')$; hence $H_s^L(E)\in(Z_1\times_{Y^{(i)}}Z_1)_p$ over $(F,F')$.
Conjugation by $f_i$ gives the corresponding memberships for $T_s^R(E)$, $\sigma^{\mathrm r}_i(E)$, $U'$, and $H_s^R(E)$.

\emph{Step~3: $V_s^L(E)$ and $V_s^R(E)$ lie in $(Z_1)_p$ over $(F,F')$.}
Choose a collar width for each of the finitely many cells of $\phi^*E$ in which coordinate $i$ is free, and let $\eta\in(0,1)$ be the minimum of these widths (\lk{definition.13.8.7}{Definition\nobreakspace 13.8.7\null }, \lk{lemma.13.8.8}{Lemma\nobreakspace 13.8.8\null }).
Under the ordered affine identification $[0,1]\cong[-1,1]$ (\lk{convention.14.3.3}{Convention\nobreakspace 14.3.3\null }, \lk{notation.13.8.1}{Notation\nobreakspace 13.8.1\null }), the lower collar width $\eta$ on $[-1,1]$ corresponds to $[0,\eta/2)$ in $[0,1]$.
By compactness of $\Delta^p$, choose a constant $w$ satisfying
\[
  0<w<\min_{q\in\Delta^p}\bigl(\rho(\phi_i(\eta/2,q))-\rho(a(q))\bigr)<\min_{q\in\Delta^p}\bigl(\rho(b(q))-\rho(a(q))\bigr).
\]
Then for every cell $\tau$ in directions $\ell\neq i$, the cell of $\rho_*E$ on $[\rho(a),\rho(b)]\times\tau$ equals $F_\tau\times_i[\rho(a),\rho(a)+w)_{\mathrm{st}}$ on $\{\rho(a)\leq x_i<\rho(a)+w\}$.

Let $v\in\{0,\varepsilon\}$ and put $W_v=(F\times_i[v,\rho(a)])\cup_i\rho_*E\in(Z_1)_p$, so that $W_0=U$ and $W_\varepsilon=d_1\sigma^{\mathrm l}_i(E)$ (\lk{lemma.14.4.5}{Lemma\nobreakspace 14.4.5\null }).
Fix a cell $[v,\rho(b)]\times\tau$ of $W_v$.
For every stratum $S\in F_\tau$, forgetting $\{x_i=\rho(a)\}$ places the connected set $S\times_i(v,\rho(a)+w)$ inside a single stratum $C$ of $W_v$.
Because $W_v$ agrees with $F_\tau\times_i(v,\rho(a))$ on the open set $\{v<x_i<\rho(a)\}$, each $S\times_i(v,\rho(a))$ is open in $C$; hence every $S\in F_\tau$ contributing to $C$ has dimension $\dim S=\dim C-1$ (\lk{section*.1296}{Proposition\nobreakspace 11.2.31\null \nobreakspace\textup{{\textup  {(i)}}\null }}).
By local finiteness and frontier separation of equal-dimension strata in $F_\tau\in\PLStrat$ (\lk{section*.1297}{Proposition\nobreakspace 11.2.31\null \nobreakspace\textup{{\textup  {(ii)}}\null }}), each $S\times_i(v,\rho(a)+w)$ is clopen in $C\cap\{v<x_i<\rho(a)+w\}$.
Therefore $W_v|_{\{v<x_i<\rho(a)+w\}}=F\times_i(v,\rho(a)+w)$, and because $\{x_i=v\}$ is a marked face restricting to $F$, we obtain $W_v|_{\{v\leq x_i<\rho(a)+w\}}=F\times_i[v,\rho(a)+w)_{\mathrm{st}}$.

Fix $0<\delta<w$.
Since $c_s\leq\rho(a)<\rho(a)+\delta$ on $\Delta^p$, applying \lk{section*.1644}{Lemma\nobreakspace 14.3.2\null \nobreakspace\textup{{\textup  {(i)}}\null }} with $m=1$ and $M=\varnothing$ gives a jointly PL strictly increasing homeomorphism $[c_s,\rho(a)+\delta]\xrightarrow{\cong}[\rho(a),\rho(a)+\delta]$ over $\Delta^p$.
Gluing it with $\id$ on $[\rho(a)+\delta,\rho(b)]$ (\lk{proposition.A.11.2}{Proposition\nobreakspace A.11.2\null }) yields a jointly PL strictly increasing homeomorphism $T\colon[c_s,\rho(b)]\xrightarrow{\cong}[\rho(a),\rho(b)]$ over $\Delta^p$.
We compare $V_s^L(E)$ and $(T^{-1})_*\rho_*E$ cellwise on the three disjoint loci partitioning $[c_s,\rho(b)]$:
\begin{enumerate}[label=\textup{(\alph*)}]
  \item \emph{Left boundary $\{x_i=c_s\}$.}
    Because $0<\varepsilon\leq c_s<\rho(a)+w$ on $\Delta^p$, the locus $\{x_i=c_s\}$ lies in the open product region $\{0<x_i<\rho(a)+w\}$ of $U=W_0$ and satisfies $\{x_i=c_s\}\cap\{x_i=0\}=\varnothing$.
    Restricting $U$ to $\{x_i=c_s\}$ therefore restricts $F\times_i(0,\rho(a)+w)$ and yields $F$ (\lk{section*.1381}{Lemma\nobreakspace 13.3.3\null \nobreakspace\textup{{\textup  {(i)}}\null }}).
    For every $q\in\Delta^p$, $T(c_s(q),q)=\rho(a(q))$, so the left face of $(T^{-1})_*\rho_*E$ is also $F$.
  \item \emph{Right boundary $\{x_i=\rho(b)\}$.}
    The locus $\{x_i=\rho(b)\}$ is a marked face of $U$ on which $T=\id$, so both $V_s^L(E)$ and $(T^{-1})_*\rho_*E$ restrict to $F'$.
  \item \emph{Interior strip $\{c_s<x_i<\rho(b)\}$.}
    This strip is covered by the open subsets $\{c_s<x_i<\rho(a)+w\}$ and $\{\rho(a)+\delta<x_i<\rho(b)\}$.
    On $\{c_s<x_i<\rho(a)+w\}$, $T$ maps $(c_s,\rho(a)+w)$ onto $(\rho(a),\rho(a)+w)$ in coordinate $i$, so both $V_s^L(E)$ and $(T^{-1})_*\rho_*E$ equal $F\times_i(c_s,\rho(a)+w)$.
    On $\{\rho(a)+\delta<x_i<\rho(b)\}$, $T=\id$, so both equal $\rho_*E$.
    On $\{c_s<x_i<\rho(b)\}$, every piece of $V_s^L(E)$ is a connected component of an open subset of a stratum of $U\in(Z_1)_p$, and every piece of $(T^{-1})_*\rho_*E$ is a stratum of an object of $\PLStrat$.
    Both partitions therefore have nonempty connected locally connected pieces and coincide by \lk{lemma.13.3.5}{Lemma\nobreakspace 13.3.5\null }.
\end{enumerate}
Hence $V_s^L(E)=(T^{-1})_*\rho_*E$.
Pulling $(T^{-1})_*\rho_*E=T^*(\rho^{-1})^*E$ back along the jointly PL chart $T^{-1}\circ\rho\circ\phi_i$ in coordinate $i$ (\lk{proposition.A.11.2}{Proposition\nobreakspace A.11.2\null }) recovers $\phi^*E\in\Grid^{\geq r}_{n,k}(m)_p$ (\lk{section*.1381}{Lemma\nobreakspace 13.3.3\null \nobreakspace\textup{{\textup  {(i)}}\null }}).
Therefore $V_s^L(E)\in(Z_1)_p$ (\lk{definition.14.4.2}{Definition\nobreakspace 14.4.2\null }) with endpoint faces $(F,F')$, and conjugation by $f_i$ gives $V_s^R(E)\in(Z_1)_p$ with endpoint faces $(F,F')$.

\emph{Step~4: the homotopies are natural over $Y^{(i)}\times Y^{(i)}$.}
Let $\beta\colon[p']\to[p]$ be an external operator, let $\alpha\colon[k']\to[k]$ be a directed operator, and let $\gamma$ be an injective spatial operator in a direction $\ell\neq i$.
Because $\varepsilon$ is constant and every operation acts solely in coordinate $i$, the arrays $\sigma^{\mathrm l}_i(E)$, $\sigma^{\mathrm r}_i(E)$, $T_s^L(E)$, $T_s^R(E)$ and the pairs $H_s^L(E)$, $H_s^R(E)$ commute with $\alpha^*$, with $\gamma^*$, and with threshold inclusions, and their pullbacks along $\abs{\beta}$ equal the same operations on $\beta^*E$ with parameter $s\circ\abs{\beta}$ (\lk{section*.1381}{Lemma\nobreakspace 13.3.3\null \nobreakspace\textup{{\textup  {(i)}}\null }}, \lk{section*.1384}{Lemma\nobreakspace 13.3.3\null \nobreakspace\textup{{\textup  {(iv)}}\null }}, \lk{lemma.14.4.5}{Lemma\nobreakspace 14.4.5\null }).
The same argument applies to the two-slab array $(F\times_i[0,\rho(a)],\rho_*E)$, and forgetting the mark $\rho(a)$ commutes with these operators by \lk{lemma.14.4.5}{Lemma\nobreakspace 14.4.5\null }. Thus its glued family $U$ is natural.
The face-refined restriction $V_s^L(E)=U\|_{[c_s,\rho(b)]_i}$ commutes with component pullback by \lk{section*.1381}{Lemma\nobreakspace 13.3.3\null \nobreakspace\textup{{\textup  {(i)}}\null }} and \lk{section*.1384}{Lemma\nobreakspace 13.3.3\null \nobreakspace\textup{{\textup  {(iv)}}\null }}. For $\gamma^*$, the slab inequalities leave the normal interval factors in coordinates $\ell\neq i$ intact (\lk{lemma.13.8.8}{Lemma\nobreakspace 13.8.8\null }). Thus restriction and forgetting those faces in either order give the same local product partitions, hence the same rowwise component partition by \lk{lemma.13.3.5}{Lemma\nobreakspace 13.3.5\null }. Threshold inclusions leave partitions unchanged. The naturality of $V_s^R$ follows by conjugating with $f_i$.
For every monotone $\theta\colon[p]\to[1]$, substituting $s=\abs{\theta}$ therefore defines natural simplicial homotopies $H^L,H^R,V^L,V^R,T^L,T^R$ over $Y^{(i)}\times Y^{(i)}$.

\emph{Step~5: endpoint equations and commuting quasi-units.}
At $s=0$, we have $\bigl((1-s)\varepsilon\bigr)|_{s=0}=\varepsilon$, $\max\{\rho(a),0\}=\rho(a)$, and $\rho_1=\rho$, so $H_0^L(E)=(F\times_i[\varepsilon,\rho(a)],\rho_*E)=(d_2\sigma^{\mathrm l}_i(E),d_0\sigma^{\mathrm l}_i(E))$.
At $s=1$, we have $\bigl((1-s)\varepsilon\bigr)|_{s=1}=0$, $\max\{\rho(a),1\}=1$, and $\rho_0=\id$, so $H_1^L(E)=(F\times_i[0,1],E)=(u_id_1E,E)$.
For $V_0^L(E)$, we have $c_s|_{s=0}=\varepsilon$, so $V_0^L(E)=U\|_{[\varepsilon,\rho(b)]_i}$.
On each cell, $W_\varepsilon=d_1\sigma^{\mathrm l}_i(E)$ and $V_0^L(E)$ both equal $F\times_i[\varepsilon,\rho(a)+w)_{\mathrm{st}}$ on $\{\varepsilon\leq x_i<\rho(a)+w\}$ by Step~3, and both equal $\rho_*E$ on $\{\rho(a)+\delta<x_i\leq\rho(b)\}$.
Since these two relatively open sets cover $[\varepsilon,\rho(b)]$, \lk{lemma.13.3.5}{Lemma\nobreakspace 13.3.5\null } yields $V_0^L(E)=d_1\sigma^{\mathrm l}_i(E)$.
At $s=1$, we have $c_s|_{s=1}=\rho(a)$, so we may take $T=\id$ on $[\rho(a),\rho(b)]$ in Step~3; hence $V_1^L(E)=\rho_*E=T_0^L(E)$, while $T_1^L(E)=(\rho_0)_*E=E$.
Conjugating by $f_i$ yields the right-hand endpoint equations, proving~\lk{section*.1700}{\textup{{\textup  {(i)}}\null }}.

Taking the $i$th moving grid lists gives the corresponding natural simplicial homotopies and endpoint equations over $\Delta^0$ on $\operatorname{List}_\bullet$.
The Segal hypothesis of \lk{definition.14.4.6}{Definition\nobreakspace 14.4.6\null } is \lk{proposition.14.4.17}{Proposition\nobreakspace 14.4.17\null }, and $\pi^{(i)}$ is a natural trivial Kan fibration (\lk{section*.1697}{Proposition\nobreakspace 14.4.16\null \nobreakspace\textup{{\textup  {(iii)}}\null }}).
For $\operatorname{List}_\bullet$, take $Y=\Delta^0$; both hypotheses hold because the spaces $\operatorname{List}_{m_0}$ are contractible (\lk{section*.1674}{Lemma\nobreakspace 14.4.3\null \nobreakspace\textup{{\textup  {(iii)}}\null }}).
Hence the data are strict unit data, and \lk{section*.1683}{Lemma\nobreakspace 14.4.7\null \nobreakspace\textup{{\textup  {(i)}}\null }} makes $u_i$ a quasi-unit in direction $i$.
For every $\ell\neq i$, inserting $[0,1]_{\mathrm{st}}$ in coordinates $i$ and $\ell$ in either order yields the same partition (\lk{section*.1509}{Lemma\nobreakspace 13.6.6\null \nobreakspace\textup{{\textup  {(ii)}}\null }}).
Hence defining $\bar u_i$ on $Y^{(\ell)}|_{m_i=0}$ by the same facet-product insertion of $[0,1]_{\mathrm{st}}$ in coordinate $i$ yields $\pi^{(\ell)}u_i=\bar u_i\pi^{(\ell)}$ and $u_\ell u_i=u_i u_\ell$, proving~\lk{section*.1701}{\textup{{\textup  {(ii)}}\null }}.
\end{proof}

\begin{construction}[Prefix inflation]
\label{con:arrgen-prefix-inflation}
Let $1\leq i\leq n$, $k\geq0$, and $m=(m_1,\ldots,m_n)\in(\Delta_{\inj}^{\op})^n$, and write $m_{<i}=(m_1,\ldots,m_{i-1})\in(\Delta_{\inj}^{\op})^{i-1}$.
For $p\geq0$ and $0\leq v\leq i-1$, given a prefix moving array $F\in\Mov^{\geq v}_{i-1,k}(m_{<i})_p$ and a tuple of moving grid lists $g=(g_j)_{j=i}^n\in\prod_{j=i}^n(\operatorname{List}_{m_j})_p$, define the cellwise product $\operatorname{Infl}_{\geq i}(F,g)$ with moving grids those of $F$ in directions $<i$ and $g_j$ in directions $j\geq i$, and on each product cell $\tau_1\times\tau_2$ ($\tau_1$ a moving cell of $F$, $\tau_2$ a moving cell of $g$) the product of $F_{\tau_1}$ with the face-stratified closed moving cell $\tau_2$ over their common parameter $q\in\Delta^p$.
\end{construction}

\begin{lemma}[Product inflation and zero-index reduction]
\label{lem:arrgen-inflation}
Fix $1\leq i\leq n$ and $k\geq0$, with $\operatorname{Infl}_{\geq i}$ as in \lk{construction.14.4.19}{Construction\nobreakspace 14.4.19\null }.
\begin{enumerate}[label=\textup{(\roman*)}]
  \item\ilb{item:arrgen-inflation-prefix-arrays-positive-indices}
    For every $0\leq v\leq i-1$, putting $r=n-i+1+v$, the map
    \[
      \operatorname{Infl}_{\geq i}\colon\Mov^{\geq v}_{i-1,k}(m_{<i})\times\prod_{j=i}^n\operatorname{List}_{m_j}\xrightarrow{\;\simeq\;}\Mov^{\geq r}_{n,k}(m)
    \]
    is a well-defined weak equivalence for every $m\in(\Delta_{\inj}^{\op})^n$, strictly natural in injective spatial, directed, external, and threshold operators.
    For every spatial direction $1\leq j\leq n$ and every operation $\Psi\in\{\sigma^{\mathrm l}_j,\sigma^{\mathrm r}_j,V_s^L,V_s^R,T_s^L,T_s^R\}$ or component $\Psi$ of $H_s^L,H_s^R$ (and likewise $u_j$) with grid counterpart $\Psi_{\mathrm{List}}$ on $\operatorname{List}_\bullet$ (\lk{construction.14.4.12}{Construction\nobreakspace 14.4.12\null }--\lk{construction.14.4.14}{Construction\nobreakspace 14.4.14\null }), it satisfies
    \begin{equations*}[rL1l]
      \Psi\bigl(\operatorname{Infl}_{\geq i}(F,g)\bigr) &= \operatorname{Infl}_{\geq i}\bigl(\Psi(F),g\bigr) & (j<i),\\
      \Psi\bigl(\operatorname{Infl}_{\geq i}(F,g)\bigr) &= \operatorname{Infl}_{\geq i}\bigl(F,(g_{\neq j},\Psi_{\mathrm{List}}(g_j))\bigr) & (j\geq i).
    \end{equations*}
    At $m_j=0$, the endpoint projection $\pi^{(j)}(\operatorname{Infl}_{\geq i}(F,g))$ depends only on $(\pi^{(j)}(F),g)$ if $j<i$, and only on $(F,g_{\neq j})$ if $j\geq i$.
  \item\ilb{item:arrgen-inflation-zero-spatial-index}
    For every $0\leq r\leq n$ and every $m\in(\Delta_{\inj}^{\op})^n$ with $m_i=0$, putting $v=\max\{0,r-(n-i+1)\}$, the map
    \[
      \operatorname{Infl}_{\geq i}\colon\Mov^{\geq v}_{i-1,k}(m_{<i})\times\prod_{j=i}^n\operatorname{List}_{m_j}\xrightarrow{\;\simeq\;}\Mov^{\geq r}_{n,k}(m_{<i},0,m_{>i})
    \]
    is a well-defined weak equivalence, strictly natural in injective spatial operators in directions $\ell\neq i$, directed operators, external operators, and thresholds.
    It satisfies the unit-compatibility equations and the last assertion of~\lk{section*.1703}{\textup{{\textup  {(i)}}\null }} for every $j\neq i$.
    If also $m_{i'}=0$ for some $i'>i$, then
    \[
      \operatorname{Infl}_{\geq i}(F,g)
      =\operatorname{Infl}_{\geq i'}\bigl(\operatorname{Infl}_{\geq i}(F,(g_j)_{i\leq j<i'}),(g_j)_{j\geq i'}\bigr),
    \]
    where the inner inflation is formed in dimension $i'-1$ with target threshold $\max\{0,r-(n-i'+1)\}$.
  \item\ilb{item:arrgen-inflation-strict-iso}
    At $i=n$ and $r=0$, the map
    \[
      \operatorname{Infl}_{\geq n}\colon\Mov^{\geq0}_{n-1,k}(m_{<n})\times\operatorname{List}_0\xrightarrow{\;\cong\;}\Mov^{\geq0}_{n,k}(m_{<n},0)
    \]
    is a strict isomorphism with inverse
    \[
      (a,E)\longmapsto\bigl(\pi^{(n)}(a,E),(a_{n,0})\bigr),
    \]
    where $Y^{\geq0,(n)}_{n,k}(m_{<n},0)=\Mov^{\geq0}_{n-1,k}(m_{<n})$ by deletion of the last coordinate (\lk{definition.14.4.11}{Definition\nobreakspace 14.4.11\null }).
\end{enumerate}
\end{lemma}
\begin{proof}[prf:arrgen-inflation]
Put $d=i-1$.

\emph{Step~1: every integer-grid cell map is $\operatorname{Infl}^t$.}
Decompose the fixed-coordinate set of a cell of $\operatorname{Box}(m)$ as $J=K\amalg L$ with $K\subseteq\{1,\ldots,d\}$ and $L\subseteq\{i,\ldots,n\}$ in~\lk{section*.1703}{\textup{{\textup  {(i)}}\null }} (leaving $t=n-i+1-\abs{L}$ free suffix coordinates), and as $J=K\amalg\{i\}\amalg L$ with $K\subseteq\{1,\ldots,d\}$ and $L\subseteq\{i+1,\ldots,n\}$ in~\lk{section*.1704}{\textup{{\textup  {(ii)}}\null }} (leaving $t=n-i-\abs{L}$ free suffix coordinates).
Set $c=n-i+1$.
The face thresholds of \lk{convention.14.3.3}{Convention\nobreakspace 14.3.3\null } satisfy four cases:
\begin{enumerate}[label=\textup{(\alph*)}]
  \item in~\lk{section*.1703}{\textup{{\textup  {(i)}}\null }} with $K=\varnothing$: the prefix cell has threshold $v$, and since $n-\min L+1\leq c\leq r$ for $L\neq\varnothing$,
    \[
      r_L=r-\abs{L}=c+v-\abs{L}=v+t;
    \]
  \item in~\lk{section*.1703}{\textup{{\textup  {(i)}}\null }} with $K\neq\varnothing$: the prefix cell has threshold $v_K=\max\{v,i-\min K\}-\abs{K}$, and
    \[
      r_J=\max\{c+v,c+i-\min K\}-\abs{K}-\abs{L}=v_K+t;
    \]
  \item in~\lk{section*.1704}{\textup{{\textup  {(ii)}}\null }} with $K=\varnothing$: since $\min J=i$,
    \[
      r_J=\max\{r,n-i+1\}-1-\abs{L}=v+t;
    \]
  \item in~\lk{section*.1704}{\textup{{\textup  {(ii)}}\null }} with $K\neq\varnothing$: since $n-\min K+1>n-i+1$ and $v+n-i=\max\{n-i,r-1\}$,
    \[
      r_J=\max\{r,n-\min K+1\}-\abs{K}-1-\abs{L}=\max\{v,i-\min K\}-\abs{K}+t,
    \]
    with $v=t=0$ when $i=n$ and $r=0$.
\end{enumerate}
Thus in both~\lk{section*.1703}{\textup{{\textup  {(i)}}\null }} and~\lk{section*.1704}{\textup{{\textup  {(ii)}}\null }}, every integer-grid cell map is the external simplicial homotopy equivalence $\operatorname{Infl}^t$ of \lk{corollary.14.3.11}{Corollary\nobreakspace 14.3.11\null } from dimension $d-\abs{K}$ to $d-\abs{K}+t$, commuting with all incidences of $\operatorname{Box}(m)=\operatorname{Box}(m_{<i})\times\prod_{j=i}^n\operatorname{Box}(m_j)$.

\emph{Step~2: the fixed-grid maps are weak equivalences.}
Because each suffix poset $\operatorname{Box}(m_j)$ has contractible nerve, constant extension from $\operatorname{Box}(m_{<i})$ induces an equivalence on derived limits.
The objectwise equivalence $\abs{\operatorname{Infl}^t}$ induces an equivalence on derived limits in $\Spa$, so \lk{section*.1666}{Lemma\nobreakspace 14.3.14\null \nobreakspace\textup{{\textup  {(i)}}\null }} makes $\Grid^{\geq v}_{i-1,k}(m_{<i})\to\Grid^{\geq r}_{n,k}(m)$ a weak equivalence.

\emph{Step~3: moving grids, naturalities, and strict isomorphism.}
Pairing a chart tuple of $F$ with charts of $(g_j)_{j=i}^n$ identifies charted inflation with
\[
  \Grid^{\geq v}_{i-1,k}(m_{<i})\times\prod_{j=1}^n\Chart_{m_j}
  \xrightarrow{\;\simeq\;}
  \Grid^{\geq r}_{n,k}(m)\times\prod_{j=1}^n\Chart_{m_j}.
\]
Two-out-of-three along the forgetful trivial Kan fibrations (\lk{section*.1695}{Proposition\nobreakspace 14.4.16\null \nobreakspace\textup{{\textup  {(i)}}\null }}, \lk{section*.1674}{Lemma\nobreakspace 14.4.3\null \nobreakspace\textup{{\textup  {(iii)}}\null }}) shows that $\operatorname{Infl}_{\geq i}$ takes values in $\Mov^{\geq r}_{n,k}(m)$ and is a weak equivalence.

We verify each strict naturality directly on cells.
External operators $\beta^*$ and directed operators $\alpha^*$ pull back both $F_{\tau_1}$ and $\tau_2$ factorwise, giving $\beta^*\operatorname{Infl}_{\geq i}(F,g)=\operatorname{Infl}_{\geq i}(\beta^*F,\beta^*g)$ and $\alpha^*\operatorname{Infl}_{\geq i}(F,g)=\operatorname{Infl}_{\geq i}(\alpha^*F,g)$ (\lk{section*.1382}{Lemma\nobreakspace 13.3.3\null \nobreakspace\textup{{\textup  {(ii)}}\null }}).
Threshold inclusions leave cell partitions unchanged and commute with $\operatorname{Infl}_{\geq i}$.
For an injective spatial operator $\theta$ in direction $\ell<i$, forgetting moving faces of $F$ commutes with product by the connected cell $\tau_2$, giving $\theta^*\operatorname{Infl}_{\geq i}(F,g)=\operatorname{Infl}_{\geq i}(\theta^*F,g)$.
For an injective spatial operator $\theta$ in direction $\ell\geq i$ ($\ell>i$ in~\lk{section*.1704}{\textup{{\textup  {(ii)}}\null }}), forgetting interior faces of $g_\ell$ replaces adjacent intervals of $g_\ell$ by their union, giving $\theta^*\operatorname{Infl}_{\geq i}(F,g)=\operatorname{Infl}_{\geq i}(F,\theta^*g)$.
If $m_i=m_{i'}=0$ with $i<i'$, put $v'=\max\{0,r-(n-i'+1)\}$.
Inflation at $i$ in dimension $i'-1$ with target threshold $v'$ has source threshold $\max\{0,v'-(i'-i)\}=\max\{0,r-(n-i+1)\}$ and inserts the lists $g_i,\ldots,g_{i'-1}$.
Inflation at $i'$ then inserts $g_{i'},\ldots,g_n$, and on every cell the result is the product defining $\operatorname{Infl}_{\geq i}(F,g)$.

For~\lk{section*.1705}{\textup{{\textup  {(iii)}}\null }}, every cell of $\operatorname{Box}(m_{<n},0)$ is $I^0\times\{0\}$ for a cell $I^0$ of $\operatorname{Box}(m_{<n})$.
By cases (c) and (d) of Step~1 with $v=t=0$, its threshold is that of $I^0$ in dimension $n-1$.
Attaching the constant point in coordinate $n$ extends every chart tuple of the prefix uniquely, so the two chart conditions of \lk{definition.14.4.2}{Definition\nobreakspace 14.4.2\null } agree.
For $n=1$, both sides consist of the unique empty prefix.
This identifies $Y^{\geq0,(n)}_{n,k}(m_{<n},0)$ with $\Mov^{\geq0}_{n-1,k}(m_{<n})$, and~\lk{section*.1705}{\textup{{\textup  {(iii)}}\null }} is \lk{section*.1697}{Proposition\nobreakspace 14.4.16\null \nobreakspace\textup{{\textup  {(iii)}}\null }} with the factors exchanged.

\emph{Step~4: unit compatibility.}
Fix $p\geq0$, $(F,g)$ in the source with image $W=\operatorname{Infl}_{\geq i}(F,g)$, and a direction $1\leq j\leq n$ (with $j\neq i$ in~\lk{section*.1704}{\textup{{\textup  {(ii)}}\null }}).
\begin{enumerate}[label=\textup{(\alph*)}]
  \item \emph{Suffix directions $j\geq i$ ($j>i$ in~\lk{section*.1704}{\textup{{\textup  {(ii)}}\null }}).}
    Every cell of $W$ is a cell of $F$ multiplied by the moving cells of $(g_\ell)_{\ell=i}^n$, so $W=F'\times_j g_j$, where $F'$ is the cellwise product of $F$ with $g_{\neq j}=(g_\ell)_{\ell\geq i,\,\ell\neq j}$.
    At $m_j=0$, projecting away $g_j$ gives $\pi^{(j)}(W)=F'$ and $u_j(W)=F'\times_j[0,1]=\operatorname{Infl}_{\geq i}(F,(g_{\neq j},u(g_j)))$.
    At $m_j=1$, write $g_j=(a<b)$ and fix a PL function $s\colon\Delta^p\to[0,1]$.
    Forgetting $\{x_j=\rho(a)\}$ on each cell gives $[0,\rho(a)]_{\mathrm{st}}\cup_j[\rho(a),\rho(b)]_{\mathrm{st}}=[0,\rho(b)]_{\mathrm{st}}$, so $U=F'\times_j[0,\rho(b)]$ and $U\|_{[c_s,\rho(b)]_j}=F'\times_j[c_s,\rho(b)]$.
    Conjugation by the reflection $f_j(x_j)=1-x_j$ yields $U'=F'\times_j[\lambda(a),1]$ and $U'\|_{[\lambda(a),d_s]_j}=F'\times_j[\lambda(a),d_s]$.
    Transport by $\rho_{1-s}$ or $\lambda_{1-s}$ in coordinate $j$ and facet products with intervals likewise act solely on $g_j$.
    Because $\varepsilon$ is the same constant for $\Mov^{\geq r}_{n,k}$ and $\operatorname{List}_\bullet$ (\lk{convention.14.4.10}{Convention\nobreakspace 14.4.10\null }), every $\Psi$ satisfies
    \[
      \Psi\bigl(\operatorname{Infl}_{\geq i}(F,g)\bigr)=\operatorname{Infl}_{\geq i}\bigl(F,(g_{\neq j},\Psi_{\mathrm{List}}(g_j))\bigr).
    \]
  \item \emph{Prefix directions $j<i$.}
    By \lk{section*.1672}{Lemma\nobreakspace 14.4.3\null \nobreakspace\textup{{\textup  {(i)}}\null }}, choose a chart tuple $\phi_{\geq i}=(\phi_i,\ldots,\phi_n)\in\prod_{\ell=i}^n(\Chart_{m_\ell})_p$ for $(g_\ell)_{\ell=i}^n$.
    For every moving cell $\tau_1$ of $F$ and every moving cell $\tau_2$ of $(g_\ell)_{\ell=i}^n$ with integer cell $\tau_2^0\in\prod_{\ell=i}^n\operatorname{Box}(m_\ell)$, the PL homeomorphism over $\DSt{k}\times\Delta^p$ given by
    \[
      \Phi_{\geq i}\colon\angles{\tau_1}\times\tau_2^0\xrightarrow{\;\cong\;}\angles{\tau_1\times\tau_2},
      \qquad
      \bigl((x_{<i},t,q),y_{\geq i}\bigr)\longmapsto\bigl(x_{<i},\phi_i(y_i,q),\ldots,\phi_n(y_n,q),t,q\bigr),
    \]
    pulls $W_{\tau_1\times\tau_2}$ back to the Cartesian product $F_{\tau_1}\times\tau_2^0$, where every stratum $\sigma$ of $\tau_2^0$ is a product of points and open intervals and hence connected.
    Since $\Phi_{\geq i}$ fixes $(x_{<i},t,q)$, it intertwines every coordinate-$j$ operation on $\angles{\tau_1\times\tau_2}$ with the corresponding operation on $\angles{\tau_1}\times\tau_2^0$.
    At $m_j=0$, projecting away $a_{j,0}$ and multiplying by $[0,1]_{\mathrm{st}}$ in coordinate $j$ act on the first factor of $\angles{\tau_1}\times\tau_2^0$; hence $\pi^{(j)}(W)$ is the cellwise product of $\pi^{(j)}(F)$ with $g$, and $u_j(\operatorname{Infl}_{\geq i}(F,g))=\operatorname{Infl}_{\geq i}(u_j(F),g)$.
    At $m_j=1$, component pullbacks and facet products in coordinate $j$ commute with $(-)\times\tau_2^0$ (\lk{section*.1382}{Lemma\nobreakspace 13.3.3\null \nobreakspace\textup{{\textup  {(ii)}}\null }}), and forgetting $\{x_j=\rho(a)\}$ or $\{x_j=\lambda(b)\}$ while keeping all faces of $\tau_2^0$ marked acts separately on each slice $\angles{\tau_1}\times\sigma$ and commutes with $(-)\times\sigma$ because $\sigma$ is connected.
    Since $\varepsilon$ is independent of $n$ and $j$, transporting back along $\Phi_{\geq i}$ shows that every $\Psi$ satisfies
    \[
      \Psi\bigl(\operatorname{Infl}_{\geq i}(F,g)\bigr)=\operatorname{Infl}_{\geq i}\bigl(\Psi(F),g\bigr).\qedhere
    \]
\end{enumerate}
\end{proof}

\begin{construction}[Unital extension of moving normal arrays]
\label{con:arrgen-unital-extension}
For $n=0$, put $\ArrayR{0}^{\geq0}_k=\abs{\Mov^{\geq0}_{0,k}}=\{\bullet\}$, $\psi_0=\id$, and $\varphi^{\geq0}_{0,k}=\id_{\{\bullet\}}$.
For $n\geq1$, by \lk{lemma.14.4.5}{Lemma\nobreakspace 14.4.5\null }, \lk{proposition.14.4.16}{Proposition\nobreakspace 14.4.16\null }, \lk{proposition.14.4.17}{Proposition\nobreakspace 14.4.17\null }, and \lk{proposition.14.4.18}{Proposition\nobreakspace 14.4.18\null }, \lk{lemma.14.4.9}{Lemma\nobreakspace 14.4.9\null } applies to $Z=\Mov^{\geq\bullet}_{n,\bullet}$ and $\cE=\Delta^{\op}\times[n]^{\op}$.
Let
\[
  \ArrayR{n}^{\geq\bullet}_\bullet\colon(\Delta^{\op})^n\times\Delta^{\op}\times[n]^{\op}\longrightarrow\Spa,
  \qquad
  (m,[k],r)\longmapsto\ArrayR{n}^{\geq r}_k(m),
\]
and let
\[
  \psi_n\colon\abs{\Mov^{\geq\bullet}_{n,\bullet}}
  \xrightarrow{\;\simeq\;}
  \ArrayR{n}^{\geq\bullet}_\bullet\big|_{(\Delta_{\inj}^{\op})^n\times\Delta^{\op}\times[n]^{\op}}
\]
be the extension supplied by \lk{section*.1691}{Lemma\nobreakspace 14.4.9\null \nobreakspace\textup{{\textup  {(i)}}\null }}, unique up to contractible choice.
With the standard-chart transport $\sigma_*$ of \lk{notation.14.4.15}{Notation\nobreakspace 14.4.15\null }, define the composite
\[
  \varphi^{\geq r}_{n,k}\colon\abs{\Norm^{\geq r}_{n,k}}
  \xrightarrow{\;\abs{\sigma_*}\;}\abs{\Mov^{\geq r}_{n,k}(1^n)}
  \xrightarrow{\;\psi_n\;}\ArrayR{n}^{\geq r}_k(1^n).
\]
\end{construction}

\begin{proposition}[Unital extensions are reduced Segal spaces with normal top cells]
\label{prop:arrgen-threshold-extension}
Let $n\geq1$, with $\ArrayR{n}^{\geq\bullet}_\bullet$, $\psi_n$, and $\varphi^{\geq r}_{n,k}$ as in \lk{construction.14.4.21}{Construction\nobreakspace 14.4.21\null }.
\begin{enumerate}[label=\textup{(\roman*)}]
  \item\ilb{item:arrgen-threshold-extension-reduced-segal-spaces-components}
    For every $k\geq0$ and $0\leq r\leq n$, $\ArrayR{n}^{\geq r}_k$ is a reduced $n$-fold Segal space (\lk{section*.3098}{Proposition\nobreakspace A.4.2\null \nobreakspace\textup{{\textup  {(iii)}}\null }}).
    Each threshold map $\ArrayR{n}^{\geq r'}_k(m)\to\ArrayR{n}^{\geq r}_k(m)$ ($r\leq r'$) is an equivalence onto a union of path components, and $\ArrayR{n}^{\geq1}_k(m)\xrightarrow{\simeq}\ArrayR{n}^{\geq0}_k(m)$ whenever some $m_i=0$.
  \item\ilb{item:arrgen-threshold-extension-inflation-equivalences}
    For $1\leq i\leq n$, $0\leq v\leq i-1$, and $0\leq r\leq n$, the inflations of \lk{lemma.14.4.20}{Lemma\nobreakspace 14.4.20\null } extend to natural equivalences
    \begin{equations*}[rL]
      \ArrayR{i-1}^{\geq v}_k(m_{<i})&\xrightarrow{\;\simeq\;}\ArrayR{n}^{\geq n-i+1+v}_k(m),\\
      \ArrayR{i-1}^{\geq\max\{0,r-(n-i+1)\}}_k(m_{<i})&\xrightarrow{\;\simeq\;}\ArrayR{n}^{\geq r}_k(m_{<i},0,m_{>i})
    \end{equations*}
    for all $m\in(\Delta^{\op})^n$ (the second natural in spatial indices $\ell\neq i$).
  \item\ilb{item:arrgen-threshold-extension-top-cell-comparison-equivalence}
    The top-cell map $\varphi^{\geq r}_{n,k}\colon\abs{\Norm^{\geq r}_{n,k}}\to\ArrayR{n}^{\geq r}_k(1^n)$ is an equivalence natural in $\Delta^{\op}\times[n]^{\op}$.
\end{enumerate}
\end{proposition}
\begin{proof}[prf:arrgen-threshold-extension]
\emph{Assertion~\lk{section*.1707}{\textup{{\textup  {(i)}}\null }}.}
When $m_i=0$, \lk{section*.1704}{Lemma\nobreakspace 14.4.20\null \nobreakspace\textup{{\textup  {(ii)}}\null }} and contractibility of $\operatorname{List}_{m_j}$ (\lk{section*.1674}{Lemma\nobreakspace 14.4.3\null \nobreakspace\textup{{\textup  {(iii)}}\null }}) show that every injective operator in directions $j>i$ acts by an equivalence on $\abs{\Mov^{\geq r}_{n,k}(m)}$.
Hence every degeneracy in directions $j>i$ acts by an equivalence on $\ArrayR{n}^{\geq r}_k$ as a section of an injective face map, proving reducedness (\lk{section*.1636}{Definition\nobreakspace 14.2.5\null \nobreakspace\textup{{\textup  {(4)}}\null }}).
Component stability of $\ArrayR{n}^{\geq r'}_k\to\ArrayR{n}^{\geq r}_k$ follows from \lk{lemma.14.4.5}{Lemma\nobreakspace 14.4.5\null }.
When some $m_i=0$, every cell of $\operatorname{Box}(m)$ has $J\neq\varnothing$, where $\max\{1,n-\min J+1\}=\max\{0,n-\min J+1\}$, giving $\Mov^{\geq1}_{n,k}(m)=\Mov^{\geq0}_{n,k}(m)$ and hence $\ArrayR{n}^{\geq1}_k(m)\xrightarrow{\simeq}\ArrayR{n}^{\geq0}_k(m)$.

\emph{Assertion~\lk{section*.1708}{\textup{{\textup  {(ii)}}\null }}.}
Let $Z$ be the source of an inflation in \lk{lemma.14.4.20}{Lemma\nobreakspace 14.4.20\null }, that is, the prefix arrays times the lists, let $W$ be its target, and let $P$ be the prefix arrays extended constantly in the remaining directions.
We extend the span
\[
  P\longleftarrow Z\xrightarrow{\;\operatorname{Infl}_{\geq i}\;}W
\]
whose left map is the projection.
In each varying direction, $Z$ and $P$ carry the strict unit data of the factor that varies and constant data on the other factors (\lk{proposition.14.4.18}{Proposition\nobreakspace 14.4.18\null }).
The projection respects these data.
The inflation commutes with the units, and by the last assertion of \lk{section*.1703}{Lemma\nobreakspace 14.4.20\null \nobreakspace\textup{{\textup  {(i)}}\null }} its endpoint projections factor through the degreewise surjective endpoint projections of $Z$.
Hence both maps extend by \lk{section*.1693}{Lemma\nobreakspace 14.4.9\null \nobreakspace\textup{{\textup  {(iii)}}\null }}.
The left map is an equivalence because the list spaces are contractible (\lk{section*.1674}{Lemma\nobreakspace 14.4.3\null \nobreakspace\textup{{\textup  {(iii)}}\null }}), and inverting it gives both displayed natural equivalences.
In the second display with $n=1$ there is no varying direction, and the equivalence is $\psi_1\circ\abs{\operatorname{Infl}_{\geq1}(-,(0))}$.

\emph{Assertion~\lk{section*.1709}{\textup{{\textup  {(iii)}}\null }}.}
Standard-chart transport $\abs{\sigma_*}$ is a weak equivalence commuting strictly with $\Delta^{\op}\times[n]^{\op}$ (\lk{section*.1696}{Proposition\nobreakspace 14.4.16\null \nobreakspace\textup{{\textup  {(ii)}}\null }}, \lk{lemma.14.4.5}{Lemma\nobreakspace 14.4.5\null }), and $\psi_n$ is a natural equivalence (\lk{construction.14.4.21}{Construction\nobreakspace 14.4.21\null }), so $\varphi^{\geq r}_{n,k}=\psi_n\circ\abs{\sigma_*}$ is a natural equivalence.
\end{proof}

\section{The Array Theorem}\label{sec:arrgen-array-theorem}

Setting $r=0$ defines the arrays $\ArrayR{n}_\bullet$ (\lk{definition.14.5.5}{Definition\nobreakspace 14.5.5\null }).
The Array Theorem (\lk{theorem.14.5.11}{Theorem\nobreakspace 14.5.11\null }) identifies their top cells with $\PastR{n}_k$, their boundaries with $\partial\PastR{n}_k$, their degree-zero truncation with $\ArrayR{n-1}_\bullet$, and unit precomposition with $-\times\R$.
\lk{proposition.14.5.14}{Proposition\nobreakspace 14.5.14\null } identifies the threshold subarrays $\ArrayR{n}^{\geq r}_k$ with arrays of dimension $n-r$.

\begin{notation}[Lower part]
\label{not:arrgen-lower-part}
Let $n\geq1$ and let $X$ be a reduced $n$-fold simplicial space.
Its \emph{lower part} is the reduced $n$-fold simplicial space $\operatorname{Low}(X)(m_1,\ldots,m_n)=X(m_1,\ldots,m_{n-1},0)$, equipped with the degeneracy map $\operatorname{low}_X\colon\operatorname{Low}(X)\to X$ in the last variable, whose component $X(m',0)\to X(m',m_n)$ is induced by $[m_n]\to[0]$.
\end{notation}

\begin{lemma}[Top-cell evaluation]
\label{lem:arrgen-top-cell-evaluation}
Let $n\geq1$ and let $X$ be a reduced $n$-fold simplicial space.
Evaluation at the top cell $\id_{c_n}\in(N_n c_n)_{1^n}$ (\lk{theorem.A.3.6}{Theorem\nobreakspace A.3.6\null }) induces a natural equivalence $\Map(N_n c_n,X)\xrightarrow{\simeq}X_{1^n}$.
Naturally in $X$, precomposition with $N_n\walkingid\colon N_n c_n\to N_n c_{n-1}$ (\lk{notation.1.1.10}{Notation\nobreakspace 1.1.10\null }) corresponds to $s_0\colon X_{1^{n-1},0}\to X_{1^n}$ in the commutative square
\[
  \dg{152}{174.77246pt}{29.634pt}{29.634pt}
\]
where the top arrow is the composite $\Map(N_n c_{n-1},X)\simeq\Map(N_{n-1}c_{n-1},X(-,0))\xrightarrow{\simeq}X_{1^{n-1},0}$.
\end{lemma}
\begin{proof}[prf:arrgen-top-cell-evaluation]
We induct on $n\geq1$.
For $n=1$, $N_1 c_1=\Delta^1$ gives $\Map(\Delta^1,X)\simeq X_1$ by the Yoneda lemma (\cite[{Theorem~8.3.3.13, \href{https://kerodon.net/tag/03NJ}{Tag\nobreakspace 03NJ}}]{Lur18}, \cite[{Proposition~8.4.2.5, \href{https://kerodon.net/tag/03W6}{Tag\nobreakspace 03W6}}]{Lur18}).
For $n\geq2$, since $c_n=\Sigma(c_{n-1})$ \cite[{Example~2.5}]{BSP21}, the suspension pushout of \lk{definition.1.1.18}{Definition\nobreakspace 1.1.18\null }, \lk{lemma.1.1.19}{Lemma\nobreakspace 1.1.19\null }, \lk{theorem.A.3.6}{Theorem\nobreakspace A.3.6\null }, and \lk{lemma.1.1.6}{Lemma\nobreakspace 1.1.6\null } presents $N_n c_n$ as a pointwise pushout along a monomorphism in $\Fun((\Delta^{\op})^n,\Spa)$:
\[
  N_n c_n\simeq(\partial\Delta^1\boxtimes\ast)\mathop{\amalg}_{\partial\Delta^1\boxtimes N_{n-1}c_{n-1}}(\Delta^1\boxtimes N_{n-1}c_{n-1}).
\]
Mapping into $X$ yields a pullback square whose right-hand corner is $\Map(N_{n-1}c_{n-1},X_{1,\bullet})\simeq X_{1^n}$ by the induction hypothesis.
On the left, reducedness makes $X_{0,\bullet}$ constant at $X_{0^n}$ (with $0^{n-1}$ initial in $(\Delta^{\op})^{n-1}$), so $\Map(\partial\Delta^1\boxtimes\ast,X)\to\Map(\partial\Delta^1\boxtimes N_{n-1}c_{n-1},X)$ is two copies of the reducedness equivalence $X_{0^n}\xrightarrow{\simeq}X_{0,1^{n-1}}$.
Hence $\Map(N_n c_n,X)\to X_{1^n}$ is an equivalence.
Since $N_n c_{n-1}=\const_n(N_{n-1}c_{n-1})$ (\lk{section*.54}{Proposition\nobreakspace 1.1.24\null \nobreakspace\textup{{\textup  {(i)}}\null }}) and $N_n\walkingid$ sends $\id_{c_n}$ to $s_0(\id_{c_{n-1}})$, the displayed square commutes.
\end{proof}

\begin{lemma}[Boundary profiles as globular-face limits]
\label{lem:arrgen-boundary-evaluation}
Let $n\geq1$ and let $X$ be a reduced $n$-fold simplicial space, with lower part $\operatorname{low}_X\colon\operatorname{Low}(X)\to X$ (\lk{notation.14.5.1}{Notation\nobreakspace 14.5.1\null }) and face poset $\Face_n$ (\lk{notation.1.1.26}{Notation\nobreakspace 1.1.26\null }).
\begin{enumerate}[label=\textup{(\roman*)}]
  \item\ilb{item:arrgen-top-cell-boundary-profiles-globular-face-limits}
    Postcomposition with $\operatorname{low}_X$ and evaluation on $N_n c_i$ ($0\leq i<n$) give natural equivalences
    \[
      \Map\bigl(N_n\partial c_n,\operatorname{Low}(X)\bigr)
      \xrightarrow[\;(\operatorname{low}_X)_*\;]{\;\simeq\;}
      \Map(N_n\partial c_n,X)
      \xrightarrow{\;\simeq\;}
      \lim_{(i,\epsilon)\in\Face_n^{\op}}X(1^i0^{n-i}),
    \]
    under which restriction along $N_n\partial c_n\to N_n c_n$ sends a top cell in $X_{1^n}$ to its proper globular face cone on $\Face_n^{\op}$.
    Here the diagram with values $X(1^i0^{n-i})$ and its cone from $X(1^n)$ are transported along evaluation from the diagram $(i,\epsilon)\mapsto\Map(N_nc_i,X)$, whose arrows are restrictions along the signed globe inclusions (\lk{notation.1.1.26}{Notation\nobreakspace 1.1.26\null }), and its restriction cone from $\Map(N_nc_n,X)$.
  \item\ilb{item:arrgen-boundary-evaluation-factorization}
    For every space $A$ and every map $A\to X_{1^n}$, the boundary restriction of $A\times N_n c_n\to X$ factors canonically through $A\times N_n\partial c_n\to\operatorname{Low}(X)\xrightarrow{\operatorname{low}_X}X$.
\end{enumerate}
\end{lemma}
\begin{proof}[prf:arrgen-boundary-evaluation]
\emph{Assertion~\lk{section*.1712}{\textup{{\textup  {(i)}}\null }}.}
Induction on $k\geq1$ using \lk{section*.58}{Lemma\nobreakspace 1.1.27\null \nobreakspace\textup{{\textup  {(ii)}}\null }} and the hemisphere decomposition $\Face_k=\Face_k^-\cup_{\Face_{k-1}}\Face_k^+$ (\lk{notation.1.1.26}{Notation\nobreakspace 1.1.26\null }) yields $N_n\partial c_n\simeq\colim_{(i,\epsilon)\in\Face_n}N_n c_i$ in $\Fun((\Delta^{\op})^n,\Spa)$.
For $0\leq i<n$, constant extension and evaluation at the last $n-i$ zeros give $\Map(N_n c_i,X)\simeq\Map(N_i c_i,X(-,0^{n-i}))$ (\lk{section*.54}{Proposition\nobreakspace 1.1.24\null \nobreakspace\textup{{\textup  {(i)}}\null }}, \lk{section*.55}{Proposition\nobreakspace 1.1.24\null \nobreakspace\textup{{\textup  {(ii)}}\null }}).
This space is $X(1^i0^{n-i})$ by \lk{lemma.14.5.2}{Lemma\nobreakspace 14.5.2\null } if $i>0$, and by the Yoneda lemma at $0^n$ if $i=0$.
Transporting the signed restriction diagram and its cone along these equivalences gives $\Map(N_n\partial c_n,X)\xrightarrow{\simeq}\lim_{\Face_n^{\op}}X(1^i0^{n-i})$ compatibly with $N_n\partial c_n\to N_n c_n$.
Since $\operatorname{Low}(X)(1^i0^{n-i})=X(1^i0^{n-i})$ for every $0\leq i<n$, postcomposition $(\operatorname{low}_X)_*$ is an equivalence.

\emph{Assertion~\lk{section*.1713}{\textup{{\textup  {(ii)}}\null }}.}
Invert $(\operatorname{low}_X)_*$ in~\lk{section*.1712}{\textup{{\textup  {(i)}}\null }} and apply the adjunction between $A\times-$ and $\Map(A,-)$.
\end{proof}

\begin{lemma}[The leading-face map is final]
\label{lem:arrgen-face-index-finality}
For every $n\geq1$, the order-preserving map
\[
  \operatorname{lead}_n\colon\cF_n^{\op}\longrightarrow\Face_n,
  \qquad
  (J,\epsilon)\longmapsto(\min J-1,\epsilon_{\min J}),
\]
from the opposite of the signed-face poset (\lk{notation.13.6.1}{Notation\nobreakspace 13.6.1\null }) to the globular face poset (\lk{notation.1.1.26}{Notation\nobreakspace 1.1.26\null }) is final.
Consequently, for every functor $D\colon\Face_n^{\op}\to\Spa$, precomposition with $\operatorname{lead}_n^{\op}$ induces an equivalence $\lim_{\Face_n^{\op}}D\xrightarrow{\simeq}\lim_{\cF_n}(D\circ\operatorname{lead}_n^{\op})$.
\end{lemma}
\begin{proof}[prf:arrgen-face-index-finality]
If $(J,\epsilon)\to(K,\eta)$ in $\cF_n$, then $J\subseteq K$ and $\eta|_J=\epsilon$, so $\min K\leq\min J$ with $\eta_{\min K}=\epsilon_{\min J}$ when equality holds; thus $\operatorname{lead}_n(K,\eta)\leq\operatorname{lead}_n(J,\epsilon)$, and $\operatorname{lead}_n\colon\cF_n^{\op}\to\Face_n$ is order-preserving.
Fix $(i,\delta)\in\Face_n$ and set $j=i+1$.
An element $(J,\epsilon)\in\cF_n^{\op}$ lies in the comma poset $(i,\delta)/\operatorname{lead}_n$ if and only if $J\subseteq\{j,\ldots,n\}$ and $\epsilon_j=\delta$ whenever $j\in J$.
The endomap $f(J,\epsilon)=(J\cup\{j\},\epsilon')$ (with $\epsilon'_j=\delta$) admits natural transformations $\id\leftarrow f\to\const_{(\{j\},\delta)}$ in $\cF_n^{\op}$, so $(i,\delta)/\operatorname{lead}_n$ is weakly contractible.
By Quillen's Theorem~A (\lk{section*.3052}{Proposition\nobreakspace A.1.3\null \nobreakspace\textup{{\textup  {(i)}}\null }}) and \cite[{Corollary~7.2.2.3, \href{https://kerodon.net/tag/02XR}{Tag\nobreakspace 02XR}}]{Lur18}, $\operatorname{lead}_n$ is final and $\operatorname{lead}_n^{\op}$ induces equivalences on limits in $\Spa$.
\end{proof}

\begin{definition}[Arrays]
\label{def:arrgen-arrays}
Put $\ArrayR{0}_\bullet=\{\bullet\}\colon\Delta^{\op}\to\Seg_0=\Spa$.
For $n\geq1$, the \emph{arrays} form the simplicial object
\[
  \ArrayR{n}_\bullet=\ArrayR{n}^{\geq0}_\bullet\colon\Delta^{\op}\longrightarrow\Seg_n
\]
of \lk{construction.14.4.21}{Construction\nobreakspace 14.4.21\null } and \lk{section*.1707}{Proposition\nobreakspace 14.4.22\null \nobreakspace\textup{{\textup  {(i)}}\null }}.
\end{definition}

\begin{notation}[Lower parts and top cells of arrays]
\label{not:arrgen-array-top-cells}
For $n\geq1$ and $k\geq0$, write $\operatorname{low}_k=\operatorname{low}_{\ArrayR{n}_k}\colon\operatorname{Low}(\ArrayR{n}_k)\to\ArrayR{n}_k$ (\lk{notation.14.5.1}{Notation\nobreakspace 14.5.1\null }) and $\varphi_k=\varphi^{\geq0}_{n,k}\colon\abs{\Norm_{n,k}}\xrightarrow{\simeq}\ArrayR{n}_k(1^n)$ (\lk{construction.14.4.21}{Construction\nobreakspace 14.4.21\null }, \lk{section*.1709}{Proposition\nobreakspace 14.4.22\null \nobreakspace\textup{{\textup  {(iii)}}\null }}).
\end{notation}

\begin{construction}[Normal models of array faces]
\label{con:arrgen-constant-chart-bridge}
For $n\geq0$, let $\cF_n^\triangleleft=\cF_n\cup\{(\varnothing,\varnothing)\}$ be the poset of signed faces of $D^n$ (\lk{notation.13.6.1}{Notation\nobreakspace 13.6.1\null }) with the full-cube object $(\varnothing,\varnothing)$ adjoined as an initial object; in particular $\cF_0^\triangleleft=\{(\varnothing,\varnothing)\}$.
For $(J,\epsilon)\in\cF_n^\triangleleft$, let $r_J$ be the face threshold at $r=0$ (\lk{notation.13.6.5}{Notation\nobreakspace 13.6.5\null }, \lk{convention.14.3.3}{Convention\nobreakspace 14.3.3\null }) and let $\mathbf1_J\in(\Delta_{\inj}^{\op})^n$ be as in \lk{notation.14.2.4}{Notation\nobreakspace 14.2.4\null } (giving $r_\varnothing=0$ and $\mathbf1_\varnothing=1^n$).
For $n=0$, put $\mathcal N^\partial_0((\varnothing,\varnothing),[k])=\mathcal M^\partial_0((\varnothing,\varnothing),[k])=\Delta^0$, $\mathcal X_0((\varnothing,\varnothing),[k])=\{\bullet\}$, and $\sigma_*=\sigma^\partial_{0,*}=\id_{\Delta^0}$.
For $n\geq1$:
\begin{enumerate}[label=\textup{(\arabic*)}]
  \item\ilb{item:arrgen-constant-chart-bridge-diagram-normal-boundary-families}
    Let $\mathcal N^\partial_n\colon\cF_n^\triangleleft\times\Delta^{\op}\to\sSet$ be the functor $((J,\epsilon),[k])\mapsto\Norm^{\geq r_J}_{n-\abs{J},k}$ with collar-profile restrictions.
  \item\ilb{item:arrgen-constant-chart-bridge-moving-array-unital-array-boundary-diagrams}
    Let $\mathcal M^\partial_n\colon\cF_n^\triangleleft\times\Delta^{\op}\to\sSet$ and $\mathcal X_n\colon\cF_n^\triangleleft\times\Delta^{\op}\to\Spa$ be the functors
    \[
      \mathcal M^\partial_n\bigl((J,\epsilon),[k]\bigr)=\Mov^{\geq0}_{n,k}(\mathbf1_J),
      \qquad
      \mathcal X_n\bigl((J,\epsilon),[k]\bigr)=\ArrayR{n}_k(\mathbf1_J),
    \]
    where $(J,\epsilon)\leq(K,\eta)$ acts in each coordinate $h\in K\setminus J$ by restriction to vertex $0$ if $\eta_h=-$ and to vertex $1$ if $\eta_h=+$ (\lk{construction.14.4.4}{Construction\nobreakspace 14.4.4\null }, \lk{definition.14.5.5}{Definition\nobreakspace 14.5.5\null }).
  \item\ilb{item:arrgen-constant-chart-bridge-standard-comparison}
    For $(J,\epsilon)\in\cF_n^\triangleleft$, let $\sigma_{J,\epsilon}$ be the chart tuple of $\mathbf1_J$ equal to $\id_{[0,1]}$ outside $J$ and to the constant $0$ for $-$ or $1$ for $+$ on $J$; at $(\varnothing,\varnothing)$, $\sigma_{(\varnothing,\varnothing)}=\sigma$ is the standard chart of \lk{notation.14.4.15}{Notation\nobreakspace 14.4.15\null }.
    Under $\Grid^{\geq0}_{n,k}(\mathbf1_J)\cong\Norm^{\geq r_J}_{n-\abs{J},k}$ (\lk{lemma.14.3.13}{Lemma\nobreakspace 14.3.13\null }), pushing forward along $\sigma_{J,\epsilon}$ defines maps
    \[
      \sigma^\partial_{n,*}(J,\epsilon)\colon\mathcal N^\partial_n\bigl((J,\epsilon),[k]\bigr)\longrightarrow\mathcal M^\partial_n\bigl((J,\epsilon),[k]\bigr).
    \]
\end{enumerate}
\end{construction}

\begin{construction}[Normal-model boundary comparison]
\label{con:arrgen-normal-model-boundary}
For $n\geq0$, with $\mathcal N^\partial_n$, $\mathcal X_n$, and $\sigma^\partial_{n,*}$ as in \lk{construction.14.5.7}{Construction\nobreakspace 14.5.7\null } and $\psi_n$ as in \lk{construction.14.4.21}{Construction\nobreakspace 14.4.21\null }, define
\[
  \operatorname{nm}_n=\psi_n\circ\abs{\sigma^\partial_{n,*}}\colon\abs{\mathcal N^\partial_n}\longrightarrow\mathcal X_n
  \qquad\text{in }\Fun\bigl(\cF_n^\triangleleft\times\Delta^{\op},\Spa\bigr).
\]
For $n\geq1$, using the natural equivalences $\abs{\ProfOp_{n,\bullet}}\xrightarrow{\simeq}\lim_{\cF_n}\abs{\mathcal N^\partial_n}|_{\cF_n}$ (\lk{section*.1614}{Theorem\nobreakspace 13.11.21\null \nobreakspace\textup{{\textup  {(ii)}}\null }}) and $\Map(N_n\partial c_n,\operatorname{Low}(\ArrayR{n}_\bullet))\xrightarrow{\simeq}\lim_{\Face_n^{\op}}\ArrayR{n}_\bullet(1^i0^{n-i})\xrightarrow{\simeq}\lim_{\cF_n}\mathcal X_n|_{\cF_n}$ (\lk{lemma.14.5.3}{Lemma\nobreakspace 14.5.3\null }, \lk{lemma.14.5.4}{Lemma\nobreakspace 14.5.4\null }, via evaluation on the top cell of $c_{\min J-1}$ at $\mathbf1_J$), define $\beta^{\mathrm{nor}}_\bullet$ in $\Fun(\Delta^{\op},\Spa)$ as the composite
\[
  \beta^{\mathrm{nor}}_\bullet\colon\abs{\ProfOp_{n,\bullet}}
  \xrightarrow{\;\simeq\;}
  \lim_{\cF_n}\abs{\mathcal N^\partial_n}|_{\cF_n}
  \xrightarrow{\;\lim\operatorname{nm}_n|_{\cF_n}\;}
  \lim_{\cF_n}\mathcal X_n|_{\cF_n}
  \xleftarrow{\;\simeq\;}
  \Map\bigl(N_n\partial c_n,\operatorname{Low}(\ArrayR{n}_\bullet)\bigr)
\]
with the rightmost equivalence inverted.
\end{construction}

\needspace{7\baselineskip}
\begin{proposition}[Normal model of array boundaries]
\label{prop:arrgen-normal-model-square}
Let $n\geq1$, with $\varphi_\bullet$ as in \lk{notation.14.5.6}{Notation\nobreakspace 14.5.6\null } and $\operatorname{nm}_n,\beta^{\mathrm{nor}}_\bullet$ as in \lk{construction.14.5.8}{Construction\nobreakspace 14.5.8\null }.
\begin{enumerate}[label=\textup{(\roman*)}]
  \item\ilb{item:arrgen-normal-model-square-naturality-comparison}
    The map $\operatorname{nm}_n\colon\abs{\mathcal N^\partial_n}\xrightarrow{\simeq}\mathcal X_n$ is a natural equivalence in $\Fun(\cF_n^\triangleleft\times\Delta^{\op},\Spa)$ satisfying $\operatorname{nm}_n(\varnothing,\varnothing)=\varphi_\bullet$.
  \item\ilb{item:arrgen-normal-model-square-boundary-comparison}
    The map $\beta^{\mathrm{nor}}_\bullet\colon\abs{\ProfOp_{n,\bullet}}\xrightarrow{\simeq}\Map(N_n\partial c_n,\operatorname{Low}(\ArrayR{n}_\bullet))$ is an equivalence, and the square
    \begin{equation}\label{eq:arrgen-normal-model-square}
      \dg{153}{252.65009pt}{31.07922pt}{30.6471pt}
    \end{equation}
    commutes in $\Fun(\Delta^{\op},\Spa)$.
    In particular, evaluating \lk{equation.14.1}{Equation\nobreakspace 14.1\null } at $d_0\colon[k-1]\to[k]$ identifies the strict identity $d_0^*\circ\abs{\partial}=\abs{\partial}\circ d_0^*$ with the naturality homotopy $d_0^*\circ\partial\simeq\partial\circ d_0^*$ in $\Map(\ArrayR{n}_k(1^n),\Map(N_n\partial c_n,\operatorname{Low}(\ArrayR{n}_{k-1})))$.
\end{enumerate}
\end{proposition}
\begin{proof}[prf:arrgen-normal-model-square]
\emph{Step~1: $\sigma^\partial_{n,*}$ is a natural weak equivalence.}
Cell restriction in $\Grid^{\geq0}_{n,k}$ is collar-profile restriction (\lk{definition.14.3.12}{Definition\nobreakspace 14.3.12\null }), and directed operators act cellwise by base change (\lk{construction.14.4.4}{Construction\nobreakspace 14.4.4\null }).
Hence pushing forward along $\sigma_{J,\epsilon}$ commutes with both, and $\sigma^\partial_{n,*}$ (\lk{construction.14.5.7}{Construction\nobreakspace 14.5.7\null }) is a strict natural transformation on $\cF_n^\triangleleft\times\Delta^{\op}$.
It is objectwise a weak equivalence of Kan complexes by \lk{proposition.14.4.16}{Proposition\nobreakspace 14.4.16\null } and \lk{section*.1674}{Lemma\nobreakspace 14.4.3\null \nobreakspace\textup{{\textup  {(iii)}}\null }}.

\emph{Step~2: the natural equivalence $\operatorname{nm}_n$.}
Since $\psi_n$ is a natural equivalence (\lk{construction.14.4.21}{Construction\nobreakspace 14.4.21\null }), $\operatorname{nm}_n=\psi_n\circ\abs{\sigma^\partial_{n,*}}$ is a natural equivalence $\abs{\mathcal N^\partial_n}\xrightarrow{\simeq}\mathcal X_n$ in $\Fun(\cF_n^\triangleleft\times\Delta^{\op},\Spa)$.
At $(\varnothing,\varnothing)$, the chart tuple $\sigma_{(\varnothing,\varnothing)}$ is the standard chart $\sigma$, so $\operatorname{nm}_n(\varnothing,\varnothing)=\psi_n\circ\abs{\sigma_*}=\varphi_\bullet$, proving~\lk{section*.1719}{\textup{{\textup  {(i)}}\null }}.

\emph{Step~3: commutativity of \lk{equation.14.1}{Equation\nobreakspace 14.1\null }.}
For each $(J,\epsilon)\in\cF_n$ with $j=\min J$, the top cell of $c_{j-1}$ gives a canonical element $e_{J,\epsilon}\in(N_n c_{j-1})(\mathbf1_J)$ (since $(\mathbf1_J)_j=0$).
Evaluation at $e_{J,\epsilon}$ is top-cell evaluation $\Map(N_n c_{j-1},\ArrayR{n}_k)\simeq\ArrayR{n}_k(1^{j-1}0^{n-j+1})$ followed by degeneracies in directions $>j$, which are equivalences because $\ArrayR{n}_k$ is reduced (\lk{section*.1707}{Proposition\nobreakspace 14.4.22\null \nobreakspace\textup{{\textup  {(i)}}\null }}).

For naturality, let $(J,\epsilon)\leq(K,\eta)$ and $h=\min K$, with $j=n+1$ and $e_{\varnothing,\varnothing}=\id_{c_n}$ if $J=\varnothing$.
Restriction to the vertices selected by $\eta$ sends $e_{J,\epsilon}$ to $e_{K,\eta}$ if $h=j$, and to the image of $e_{K,\eta}$ under the globe inclusion $\sigma_{h-1}^{\eta_h}\colon c_{h-1}\to c_{j-1}$ if $h<j$.
Hence evaluation at the elements $e_{J,\epsilon}$ is a natural equivalence
\[
  \bigl((i,\delta)\longmapsto\ArrayR{n}_\bullet(1^i0^{n-i})\bigr)\circ\operatorname{lead}_n^{\op}
  \xrightarrow{\;\simeq\;}
  \mathcal X_n|_{\cF_n};
\]
at $(\varnothing,\varnothing)$, the corresponding evaluation is the equivalence $\Map(N_n c_n,\ArrayR{n}_\bullet)\xrightarrow{\simeq}\ArrayR{n}_\bullet(1^n)$ of \lk{lemma.14.5.2}{Lemma\nobreakspace 14.5.2\null }.
Together with \lk{section*.1614}{Theorem\nobreakspace 13.11.21\null \nobreakspace\textup{{\textup  {(ii)}}\null }}, \lk{lemma.14.5.3}{Lemma\nobreakspace 14.5.3\null }, and \lk{lemma.14.5.4}{Lemma\nobreakspace 14.5.4\null }, this yields a commutative diagram in $\Fun(\Delta^{\op},\Spa)$:
\[
  \dg{154}{407.00714pt}{29.56279pt}{29.56279pt}
\]
By~\lk{section*.1719}{\textup{{\textup  {(i)}}\null }}, $\lim\operatorname{nm}_n|_{\cF_n}$ is an equivalence, so $\beta^{\mathrm{nor}}_\bullet$ (\lk{construction.14.5.8}{Construction\nobreakspace 14.5.8\null }) is an equivalence making \lk{equation.14.1}{Equation\nobreakspace 14.1\null } commute in $\Fun(\Delta^{\op},\Spa)$.
The final assertion follows by evaluating this commutative square in $\Fun(\Delta^{\op},\Spa)$ on $d_0\colon[k-1]\to[k]$, proving~\lk{section*.1720}{\textup{{\textup  {(ii)}}\null }}.
\end{proof}

\begin{construction}[Truncation of arrays]
\label{con:arrgen-truncation}
Let $n\geq1$, and let $\iota=\operatorname{Infl}_{\geq n}\colon\Mov^{\geq0}_{n-1,\bullet}(m_{<n})\times\operatorname{List}_0\xrightarrow{\cong}\Mov^{\geq0}_{n,\bullet}(m_{<n},0)$ be the strict isomorphism of \lk{section*.1705}{Lemma\nobreakspace 14.4.20\null \nobreakspace\textup{{\textup  {(iii)}}\null }}.
Put $\iota_0=\iota(-,0)\colon\Mov^{\geq0}_{n-1,\bullet}\to\Mov^{\geq0}_{n,\bullet}(-,0)$.
By \lk{section*.1704}{Lemma\nobreakspace 14.4.20\null \nobreakspace\textup{{\textup  {(ii)}}\null }} and \lk{section*.1674}{Lemma\nobreakspace 14.4.3\null \nobreakspace\textup{{\textup  {(iii)}}\null }}, $\iota_0$ is a unit-compatible weak equivalence natural in $(\Delta_{\inj}^{\op})^{n-1}\times\Delta^{\op}$.
For $n\geq2$, by uniqueness in \lk{lemma.14.4.9}{Lemma\nobreakspace 14.4.9\null }, the restriction of $(\ArrayR{n-1}^{\geq\bullet}_\bullet,\psi_{n-1})$ to threshold $0$ is the unital extension of $\Mov^{\geq0}_{n-1,\bullet}$, and the restriction of $(\ArrayR{n}^{\geq\bullet}_\bullet,\psi_n)$ to $m_n=0$ and threshold $0$ is the unital extension of $\Mov^{\geq0}_{n,\bullet}(-,0)$; let
\[
  \tau_n\colon\ArrayR{n-1}_\bullet\longrightarrow\ArrayR{n}_\bullet(-,0)
  \qquad\text{in }\Fun(\Delta^{\op},\Seg_{n-1})
\]
be the extension of $\abs{\iota_0}$ supplied by \lk{section*.1693}{Lemma\nobreakspace 14.4.9\null \nobreakspace\textup{{\textup  {(iii)}}\null }}, satisfying $\tau_n\circ\psi_{n-1}\simeq\psi_n\circ\abs{\iota_0}$ in $\Fun((\Delta_{\inj}^{\op})^{n-1}\times\Delta^{\op},\Spa)$.
For $n=1$, where $\ArrayR{0}_\bullet=\abs{\Mov^{\geq0}_{0,\bullet}}$ and $\psi_0=\id$, put $\tau_1=\psi_1\circ\abs{\iota_0}$.
\end{construction}

\needspace{8\baselineskip}
\begin{theorem}[The Array Theorem]
\label{thm:arrgen-array}
Let $n\geq1$, with $\ArrayR{n}_\bullet$ as in \lk{definition.14.5.5}{Definition\nobreakspace 14.5.5\null }, $\varphi_k$ as in \lk{notation.14.5.6}{Notation\nobreakspace 14.5.6\null }, $\beta^{\mathrm{nor}}_k$ as in \lk{construction.14.5.8}{Construction\nobreakspace 14.5.8\null }, and $\tau_n$ as in \lk{construction.14.5.10}{Construction\nobreakspace 14.5.10\null }.
\begin{enumerate}[label=\textup{(\roman*)}]
  \item\ilb{item:arrgen-array-top-cells-boundaries}
    Naturally in $[k]\in\Delta^{\op}$, the composites
    \begin{equations*}[rL]
      \Map\bigl(N_n c_n,\ArrayR{n}_k\bigr)
        &\xrightarrow{\;\simeq\;}\ArrayR{n}_k(1^n)
        \xleftarrow[\;\varphi_k\;]{\;\simeq\;}\abs{\Norm_{n,k}}
        \xrightarrow{\;\simeq\;}\PastR{n}_k,\\
      \Map\bigl(N_n\partial c_n,\ArrayR{n}_k\bigr)
        &\xleftarrow[\;(\operatorname{low}_k)_*\;]{\;\simeq\;}\Map\bigl(N_n\partial c_n,\operatorname{Low}(\ArrayR{n}_k)\bigr)\\
        &\xleftarrow[\;\beta^{\mathrm{nor}}_k\;]{\;\simeq\;}\abs{\ProfOp_{n,k}}
        \xrightarrow{\;\simeq\;}\partial\PastR{n}_k
    \end{equations*}
    are equivalences commuting with boundary restriction.
  \item\ilb{item:arrgen-array-truncation}
    The truncation map
    \[
      \tau_n\colon\ArrayR{n-1}_\bullet\xrightarrow{\;\simeq\;}\ArrayR{n}_\bullet(-,0)
    \]
    is an equivalence in $\Fun(\Delta^{\op},\Seg_{n-1})$.
  \item\ilb{item:arrgen-array-units}
    Naturally in $[k]\in\Delta^{\op}$, under~\lk{section*.1722}{\textup{{\textup  {(i)}}\null }} and~\lk{section*.1723}{\textup{{\textup  {(ii)}}\null }}, precomposition with $N_n\walkingid\colon N_n c_n\to N_n c_{n-1}$ corresponds to $-\times\R$ in the commutative square
    \[
      \dg{155}{241.59906pt}{31.52213pt}{31.52213pt}
    \]
\end{enumerate}
\end{theorem}
\begin{proof}[prf:arrgen-array]
\emph{Assertion~\lk{section*.1722}{\textup{{\textup  {(i)}}\null }}.}
In the first composite, the arrows are equivalences natural in $[k]\in\Delta^{\op}$ by \lk{lemma.14.5.2}{Lemma\nobreakspace 14.5.2\null }, \lk{section*.1709}{Proposition\nobreakspace 14.4.22\null \nobreakspace\textup{{\textup  {(iii)}}\null }}, and \lk{corollary.13.9.4}{Corollary\nobreakspace 13.9.4\null }.
In the second composite, the arrows are equivalences natural in $[k]\in\Delta^{\op}$ by \lk{section*.1712}{Lemma\nobreakspace 14.5.3\null \nobreakspace\textup{{\textup  {(i)}}\null }}, \lk{section*.1720}{Proposition\nobreakspace 14.5.9\null \nobreakspace\textup{{\textup  {(ii)}}\null }}, and \lk{corollary.13.9.4}{Corollary\nobreakspace 13.9.4\null }.
By \lk{equation.14.1}{Equation\nobreakspace 14.1\null } and \lk{corollary.13.9.4}{Corollary\nobreakspace 13.9.4\null }, the two composites commute with boundary restriction in $\Fun(\Delta^{\op},\Spa)$.

\emph{Assertion~\lk{section*.1723}{\textup{{\textup  {(ii)}}\null }}.}
In \lk{construction.14.5.10}{Construction\nobreakspace 14.5.10\null }, $\tau_n\circ\psi_{n-1}\simeq\psi_n\circ\abs{\iota_0}$, and $\abs{\iota_0}$, $\psi_{n-1}$, and $\psi_n$ are objectwise equivalences (\lk{lemma.14.4.20}{Lemma\nobreakspace 14.4.20\null }, \lk{construction.14.4.21}{Construction\nobreakspace 14.4.21\null }).
Hence $\tau_n$ is an equivalence at every multi-index and therefore an equivalence in $\Fun(\Delta^{\op},\Seg_{n-1})$.

\emph{Assertion~\lk{section*.1724}{\textup{{\textup  {(iii)}}\null }}.}
Under $\Mov^{\geq0}_{n-1,k}(1^{n-1})\times\operatorname{List}_0\cong\Mov^{\geq0}_{n,k}(1^{n-1},0)$ and standard unit-interval charts $\sigma$, every $F\in\Norm_{n-1,k,p}$ satisfies
\[
  u_n\bigl(\iota_0(\sigma_*F)\bigr)=(\sigma_*F)\times_n[0,1]=\sigma_*\bigl(F\times[-1,1]_{\mathrm{st}}\bigr)=\sigma_*(\operatorname{Infl}_n F)
\]
in $\Mov^{\geq0}_{n,k}(1^n)_p$, naturally in $[k]$ and $[p]$.
Under $\psi_n$, the degeneracy $s_0$ in direction $n$ is equivalent to $\abs{u_n}$ (\lk{section*.1692}{Lemma\nobreakspace 14.4.9\null \nobreakspace\textup{{\textup  {(ii)}}\null }}).
Realizing, composing with $\psi_n$, and using $\tau_n\circ\psi_{n-1}\simeq\psi_n\circ\abs{\iota_0}$ (\lk{construction.14.5.10}{Construction\nobreakspace 14.5.10\null }) yields
\[
  \varphi^{\geq0}_{n,\bullet}\circ\abs{\operatorname{Infl}_n}\simeq s_0\circ\tau_n(1^{n-1})\circ\varphi^{\geq0}_{n-1,\bullet}
  \qquad\text{in }\Fun(\Delta^{\op},\Spa).
\]
By \lk{lemma.14.5.2}{Lemma\nobreakspace 14.5.2\null }, $s_0$ corresponds to $(N_n\walkingid)^*$.
By \lk{proposition.13.8.17}{Proposition\nobreakspace 13.8.17\null } and \lk{corollary.13.9.4}{Corollary\nobreakspace 13.9.4\null }, $\abs{\operatorname{Infl}_n}$ corresponds to $-\times\R\colon\PastR{n-1}_k\to\PastR{n}_k$.
Hence $(N_n\walkingid)^*$ corresponds to $-\times\R$ under~\lk{section*.1722}{\textup{{\textup  {(i)}}\null }} and~\lk{section*.1723}{\textup{{\textup  {(ii)}}\null }}, which is~\lk{section*.1724}{\textup{{\textup  {(iii)}}\null }}.
\end{proof}

\begin{proposition}[Normal models on faces containing $n$]
\label{prop:arrgen-normal-model-faces}
Let $n\geq1$, with $\operatorname{nm}_n$ as in \lk{construction.14.5.8}{Construction\nobreakspace 14.5.8\null } and $\tau_n$ as in \lk{construction.14.5.10}{Construction\nobreakspace 14.5.10\null }.
For every $(K,\eta)\in\cF_{n-1}^\triangleleft$ and $\delta\in\{-,+\}$, writing $(K\cup\{n\},(\eta,\delta))\in\cF_n$ for the signed face with sign $\delta$ at $n$, we have
\[
  \operatorname{nm}_n\bigl(K\cup\{n\},(\eta,\delta)\bigr)\simeq\tau_n(\mathbf1_K)\circ\operatorname{nm}_{n-1}(K,\eta)
  \qquad\text{in }\Fun\bigl(\cF_{n-1}^\triangleleft\times\Delta^{\op},\Spa\bigr).
\]
\end{proposition}
\begin{proof}[prf:arrgen-normal-model-faces]
We identify the constant-chart pushforward on a face containing $n$ with the pushforward in dimension $n-1$ followed by $\iota_{g_\delta}$, then join $\iota_{g_\delta}$ to $\iota_0$.
Let $\iota=\operatorname{Infl}_{\geq n}\colon\Mov^{\geq0}_{n-1,\bullet}(m_{<n})\times\operatorname{List}_0\xrightarrow{\cong}\Mov^{\geq0}_{n,\bullet}(m_{<n},0)$ be the strict isomorphism of \lk{section*.1705}{Lemma\nobreakspace 14.4.20\null \nobreakspace\textup{{\textup  {(iii)}}\null }}.
For every vertex $g\in\operatorname{List}_0$, write $\iota_g=\iota(-,g)$, so that $\iota_0$ is the map of \lk{construction.14.5.10}{Construction\nobreakspace 14.5.10\null }.
Fix $\delta\in\{-,+\}$, and let $g_-=0$ and $g_+=1$ be the corresponding vertices of $\operatorname{List}_0$.

\emph{Step~1: the face diagrams restrict to dimension $n-1$.}
The map $(K,\eta)\mapsto(K\cup\{n\},(\eta,\delta))$ identifies $\cF_{n-1}^\triangleleft$ with the subposet of $\cF_n^\triangleleft$ of signed faces containing $n$ with sign $\delta$ (\lk{notation.13.6.1}{Notation\nobreakspace 13.6.1\null }, \lk{construction.14.5.7}{Construction\nobreakspace 14.5.7\null }).
For $K\neq\varnothing$, the face thresholds of \lk{convention.14.3.3}{Convention\nobreakspace 14.3.3\null } at $r=0$ satisfy
\[
  r_{K\cup\{n\}}=(n-\min K+1)-\abs{K}-1=r_K,
\]
with the right-hand side computed in dimension $n-1$, and $r_{\{n\}}=0=r_\varnothing$.
Restricted along this map, $\mathcal N^\partial_n$ (\lk{construction.14.5.7}{Construction\nobreakspace 14.5.7\null }) coincides with $\mathcal N^\partial_{n-1}$: the objects agree by the threshold identities, and the arrows are collar-profile restrictions in the coordinates of $K'\setminus K\subseteq\{1,\ldots,n-1\}$ in both.
Since $\mathbf1_{K\cup\{n\}}=(\mathbf1_K,0)$ (\lk{notation.14.2.4}{Notation\nobreakspace 14.2.4\null }), $\mathcal M^\partial_n$ restricts to $(K,\eta)\mapsto\Mov^{\geq0}_{n,\bullet}(\mathbf1_K,0)$ with vertex restrictions in the coordinates of $K$.
The cells of the grid $\cG_{(\mathbf1_K,0)}$ are the products $I'\times\{0\}$ of the cells $I'$ of $\cG_{\mathbf1_K}$ (\lk{definition.14.3.12}{Definition\nobreakspace 14.3.12\null }), with $J(I'\times\{0\})=J(I')\cup\{n\}$, the same ordered affine chart, and the same threshold $r_{J(I')\cup\{n\}}=r_{J(I')}$.
Hence the isomorphisms $\Grid^{\geq0}_{n,k}(\mathbf1_K,0)\cong\Norm^{\geq r_K}_{n-1-\abs{K},k}\cong\Grid^{\geq0}_{n-1,k}(\mathbf1_K)$ of \lk{lemma.14.3.13}{Lemma\nobreakspace 14.3.13\null } (and of \lk{section*.1664}{Definition\nobreakspace 14.3.12\null \nobreakspace\textup{{\textup  {(2)}}\null }} for the lower grid when $n=1$) are compatible with this cell identification.

\emph{Step~2: $\sigma^\partial_{n,*}(K\cup\{n\},(\eta,\delta))=\iota_{g_\delta}\circ\sigma^\partial_{n-1,*}(K,\eta)$.}
The chart tuple $\sigma_{K\cup\{n\},(\eta,\delta)}$ is $\sigma_{K,\eta}$ followed by the constant $g_\delta$ in coordinate $n$ (\lk{section*.1718}{Construction\nobreakspace 14.5.7\null \nobreakspace\textup{{\textup  {(3)}}\null }}).
Pushing a family forward along it therefore multiplies each cell of its pushforward along $\sigma_{K,\eta}$ by the point $\{g_\delta\}$, giving
\[
  \sigma^\partial_{n,*}\bigl(K\cup\{n\},(\eta,\delta)\bigr)=\iota_{g_\delta}\circ\sigma^\partial_{n-1,*}(K,\eta)
\]
strictly, naturally in $(K,\eta)\in\cF_{n-1}^\triangleleft$ and $[k]\in\Delta^{\op}$.

\emph{Step~3: the homotopy from $\iota_0$ to $\iota_{g_\delta}$.}
A $1$-simplex $\gamma$ of $\operatorname{List}_0$ from $0$ to $g_\delta$ (\lk{section*.1674}{Lemma\nobreakspace 14.4.3\null \nobreakspace\textup{{\textup  {(iii)}}\null }}) gives the simplicial homotopy $\iota\circ(\id\times\gamma)$ from $\iota_0$ to $\iota_{g_\delta}$, natural in $(\Delta_{\inj}^{\op})^{n-1}\times\Delta^{\op}$.
Realizing, composing with $\psi_n$, and using $\tau_n\circ\psi_{n-1}\simeq\psi_n\circ\abs{\iota_0}$ (\lk{construction.14.5.10}{Construction\nobreakspace 14.5.10\null }) together with \lk{construction.14.5.8}{Construction\nobreakspace 14.5.8\null } yields
\[
  \operatorname{nm}_n\bigl(K\cup\{n\},(\eta,\delta)\bigr)
  =\psi_n\circ\abs{\iota_{g_\delta}}\circ\abs{\sigma^\partial_{n-1,*}(K,\eta)}
  \simeq\tau_n(\mathbf1_K)\circ\psi_{n-1}\circ\abs{\sigma^\partial_{n-1,*}(K,\eta)}
  =\tau_n(\mathbf1_K)\circ\operatorname{nm}_{n-1}(K,\eta),
\]
naturally in $(K,\eta)\in\cF_{n-1}^\triangleleft$ and $[k]\in\Delta^{\op}$.
\end{proof}

\begin{proposition}[Degeneracies of arrays are facet products]
\label{prop:arrgen-array-degeneracies}
Let $n\geq1$, $k\geq0$, and $1\leq i\leq n$.
The map $\const_i(\ArrayR{n}_k|_{m_i=0})\to\ArrayR{n}_k$ adjoint to the identity of $\ArrayR{n}_k|_{m_i=0}$ is the unital extension of the facet-product map
\[
  \times_i\colon Y^{\geq0,(i)}_{n,k}\times\operatorname{List}_\bullet\longrightarrow\Mov^{\geq0}_{n,k},
  \qquad
  (F,g)\longmapsto F\times_i g
\]
(\lk{definition.14.4.11}{Definition\nobreakspace 14.4.11\null }, \lk{construction.14.4.12}{Construction\nobreakspace 14.4.12\null }).
Under the direction-$i$ Segal equivalence
\begin{equations*}[rL]
  \ArrayR{n}_k(m_{<i},\ell,m_{>i})
  &\xrightarrow{\;\simeq\;}
  \ArrayR{n}_k(m_{<i},1,m_{>i})
  \mathop{\times}_{\ArrayR{n}_k(m_{<i},0,m_{>i})}\cdots\\
  &\qquad\mathop{\times}_{\ArrayR{n}_k(m_{<i},0,m_{>i})}
  \ArrayR{n}_k(m_{<i},1,m_{>i}),
\end{equations*}
each degeneracy $s_j$ in direction $i$ ($0\leq j\leq\ell-1$) inserts $\abs{u_i}$ as the $(j+1)$st factor.
\end{proposition}
\begin{proof}[prf:arrgen-array-degeneracies]
Write $Y=Y^{\geq0,(i)}_{n,k}$ and $W(m)=Y(m_{\hat i})\times\operatorname{List}_{m_i}$, where $m_{\hat i}$ omits the entry $m_i$, so that $\times_i$ is a map $W\to\Mov^{\geq0}_{n,k}$.
The remaining coordinates keep their names when coordinate $i$ is deleted.

\emph{Step~1: $Y\cong\Mov^{\geq n-i}_{n-1,k}$.}
At $m_i=0$ every cell fixes coordinate $i$.
The face thresholds at $r=0$ satisfy $r_{\{i\}}=n-i$ (\lk{notation.13.6.5}{Notation\nobreakspace 13.6.5\null }), and $r_{\{i\}\cup J}$ is the face threshold of $J$ in dimension $n-1$ at threshold $n-i$ (\lk{section*.1509}{Lemma\nobreakspace 13.6.6\null \nobreakspace\textup{{\textup  {(ii)}}\null }}).
Hence deleting the constant point in coordinate $i$ identifies the cells, their normal families, and the chart condition of \lk{definition.14.4.11}{Definition\nobreakspace 14.4.11\null } with those of $\Mov^{\geq n-i}_{n-1,k}$ (\lk{definition.14.3.12}{Definition\nobreakspace 14.3.12\null }, \lk{definition.14.4.2}{Definition\nobreakspace 14.4.2\null }), compatibly with all operators in the remaining directions (\lk{construction.14.4.4}{Construction\nobreakspace 14.4.4\null }).

\emph{Step~2: strict unit data on $W$.}
By Step~1, $Y$ takes values in Kan complexes and $\abs{Y}$ is a non-unital category object in every direction $j\neq i$ (\lk{proposition.14.4.16}{Proposition\nobreakspace 14.4.16\null }, \lk{proposition.14.4.17}{Proposition\nobreakspace 14.4.17\null }).
Each $\operatorname{List}_{m_i}$ is a contractible Kan complex (\lk{section*.1674}{Lemma\nobreakspace 14.4.3\null \nobreakspace\textup{{\textup  {(iii)}}\null }}).
Hence $W$ takes values in Kan complexes, and the projection $\abs{W}\to\abs{Y}$ is an equivalence onto a diagram constant in direction $i$, so $\abs{W}$ is a non-unital category object in every direction.

By \lk{section*.1701}{Proposition\nobreakspace 14.4.18\null \nobreakspace\textup{{\textup  {(ii)}}\null }}, $\operatorname{List}_\bullet$ carries strict unit data in direction $i$ with endpoint $\Delta^0$, and $Y$ carries commuting strict unit data in every direction $j\neq i$, with endpoint projections $\pi_Y^{(j)}\colon Y|_{m_j=0}\to Y^{(j)}$.
Their products with the identity of the other factor are strict unit data on $W$ with endpoint projections
\[
  \pr_1\colon Y\times\operatorname{List}_0\to Y
  \quad\text{in direction }i,
  \qquad
  \pi_Y^{(j)}\times\id\colon Y|_{m_j=0}\times\operatorname{List}_\bullet\to Y^{(j)}\times\operatorname{List}_\bullet
  \quad\text{in direction }j\neq i.
\]
Indeed, for a varying factor $D$ with endpoint $E$ and a fixed factor $C$, the fibre product of \lk{definition.14.4.6}{Definition\nobreakspace 14.4.6\null } is $(D_1\times_E D_1)\times C$, so the homotopies of $D$ times $\id_C$ lie over $(E\times C)^2$.
Units in direction $i$ and in a direction $j\neq i$ act on different factors, hence commute.

\emph{Step~3: $\times_i$ is a unit-compatible map.}
By \lk{section*.1700}{Proposition\nobreakspace 14.4.18\null \nobreakspace\textup{{\textup  {(i)}}\null }}, $\times_i$ takes values in $\Mov^{\geq0}_{n,k}$ and is natural in the directions $j\neq i$.
For an injective operator $\theta\colon[a]\to[m_i]$ in direction $i$, forgetting the marks between $g_{\theta(h-1)}$ and $g_{\theta(h)}$ joins the strips over each stratum $S$ of $F_\tau$ into the bundle of open intervals $(g_{\theta(h-1)},g_{\theta(h)})$ over $S$, which is connected.
Hence $\theta^*(F\times_i g)=F\times_i\theta^*g$ (\lk{section*.1677}{Construction\nobreakspace 14.4.4\null \nobreakspace\textup{{\textup  {(2)}}\null }}).

At $m_i=0$, $\times_i$ is the inverse of the isomorphism $\Mov^{\geq0}_{n,k}|_{m_i=0}\cong\operatorname{List}_0\times Y$ of \lk{section*.1697}{Proposition\nobreakspace 14.4.16\null \nobreakspace\textup{{\textup  {(iii)}}\null }}, up to the order of the factors.
Hence $\pi^{(i)}(F\times_i g)=F$, and $u_i(F\times_i g)=F\times_i[0,1]$ is the image of the unit $(F,[0,1])$ of $W$.
In a direction $j\neq i$, let $e_j\colon Y^{(j)}\to Y|_{m_j=0}$ attach the constant point $0$ in coordinate $j$, and put
\[
  b_j\colon Y^{(j)}\times\operatorname{List}_\bullet\longrightarrow Y^{\geq0,(j)}_{n,k},
  \qquad
  b_j(H,g)=\pi^{(j)}(e_jH\times_i g).
\]
Since $\pi^{(j)}$ discards the point in coordinate $j$, we have $\pi^{(j)}(F\times_i g)=b_j(\pi_Y^{(j)}F,g)$.
Both $u_j(F\times_i g)$ and $u_j(F)\times_i g$ are the product of $\pi_Y^{(j)}F$ with $[0,1]_{\mathrm{st}}$ in coordinate $j$ and the cells of $g$ in coordinate $i$, so they are equal.

\emph{Step~4: the extension of $\times_i$ is $\const_i(\ArrayR{n}_k|_{m_i=0})\to\ArrayR{n}_k$.}
Put $\widehat Y=\ArrayR{n-1}^{\geq n-i}_k$.
The projection $\abs{W}\to\abs{Y}$ followed by $\psi_{n-1}$ exhibits $\const_i\widehat Y$ as the unital extension of $W$ (\lk{construction.14.4.21}{Construction\nobreakspace 14.4.21\null }, \lk{section*.1691}{Lemma\nobreakspace 14.4.9\null \nobreakspace\textup{{\textup  {(i)}}\null }}).
By Step~3 and \lk{section*.1693}{Lemma\nobreakspace 14.4.9\null \nobreakspace\textup{{\textup  {(iii)}}\null }}, $\abs{\times_i}$ extends to a map $\const_i\widehat Y\to\ArrayR{n}_k$, whose $[0]$-component in direction $i$ is an equivalence $e\colon\widehat Y\xrightarrow{\simeq}\ArrayR{n}_k|_{m_i=0}$.
Since $[0]$ is initial in $\Delta^{\op}$, the adjunction $\const_i\dashv\ev_{[0]}$ identifies this extension with the map adjoint to $e$, and hence, under $\const_i(e)$, with the map adjoint to the identity of $\ArrayR{n}_k|_{m_i=0}$.

\emph{Step~5: $s_j$ inserts $\abs{u_i}$.}
In every category object, the $(j,j+1)$-edge of $s_j(x)$ is $s_0$ of the $j$th vertex of $x$ and the remaining edges are those of $x$.
Under $\psi_n$, we have $s_0\simeq\abs{u_i}$ (\lk{section*.1692}{Lemma\nobreakspace 14.4.9\null \nobreakspace\textup{{\textup  {(ii)}}\null }}), which is the Segal description of $s_j$.
\end{proof}

\needspace{7\baselineskip}
\begin{proposition}[Arrays of threshold $r$ are arrays of dimension $n-r$]
\label{prop:arrgen-threshold-subarrays}
Let $n\geq1$ and $k\geq0$.
\begin{enumerate}[label=\textup{(\roman*)}]
  \item\ilb{item:arrgen-threshold-subarrays-lower-part}
    The lower-part map $\operatorname{low}_k\colon\operatorname{Low}(\ArrayR{n}_k)\to\ArrayR{n}_k$ (\lk{notation.14.5.6}{Notation\nobreakspace 14.5.6\null }) factors through an equivalence
    \[
      \operatorname{Low}\bigl(\ArrayR{n}_k\bigr)\xrightarrow{\;\simeq\;}\ArrayR{n}^{\geq1}_k.
    \]
  \item\ilb{item:arrgen-threshold-subarrays-iterated-identities}
    For every $1\leq i\leq n$, extension from $\ArrayR{i-1}_k\simeq\ArrayR{n}_k(-,0^{n-i+1})$ by $n-i+1$ spatial identities is an equivalence
    \[
      \ArrayR{i-1}_k\xrightarrow{\;\simeq\;}\ArrayR{n}^{\geq n-i+1}_k
    \]
    inverse to vertex restriction.
\end{enumerate}
\end{proposition}
\begin{proof}[prf:arrgen-threshold-subarrays]
\emph{Assertion~\lk{section*.1728}{\textup{{\textup  {(i)}}\null }}.}
At $i=n$, we have $Y^{\geq0,(n)}_{n,k}=\Mov^{\geq0}_{n-1,k}$ (\lk{section*.1705}{Lemma\nobreakspace 14.4.20\null \nobreakspace\textup{{\textup  {(iii)}}\null }}), so the facet-product map $\times_n$ is the inflation $\operatorname{Infl}_{\geq n}\colon\Mov^{\geq0}_{n-1,k}\times\operatorname{List}_\bullet\xrightarrow{\simeq}\Mov^{\geq1}_{n,k}$ of \lk{section*.1703}{Lemma\nobreakspace 14.4.20\null \nobreakspace\textup{{\textup  {(i)}}\null }} at $v=0$, $r=1$, followed by the inclusion $\Mov^{\geq1}_{n,k}\subseteq\Mov^{\geq0}_{n,k}$.
By \lk{proposition.14.5.13}{Proposition\nobreakspace 14.5.13\null } and \lk{section*.1708}{Proposition\nobreakspace 14.4.22\null \nobreakspace\textup{{\textup  {(ii)}}\null }}, $\operatorname{low}_k$ factors through an equivalence $\operatorname{Low}(\ArrayR{n}_k)\xrightarrow{\simeq}\ArrayR{n}^{\geq1}_k$.

\emph{Assertion~\lk{section*.1729}{\textup{{\textup  {(ii)}}\null }}.}
For $1\leq i\leq n$, \lk{section*.1708}{Proposition\nobreakspace 14.4.22\null \nobreakspace\textup{{\textup  {(ii)}}\null }} at $v=0$ and $r=n-i+1$ yields an equivalence $\ArrayR{i-1}_k\xrightarrow{\simeq}\ArrayR{n}^{\geq n-i+1}_k$.
At $m_{\geq i}=0^{n-i+1}$ every cell fixes $i$, so its face thresholds at $r=0$ and at $r=n-i+1$ coincide, and $\ArrayR{n}^{\geq n-i+1}_k(-,0^{n-i+1})\xrightarrow{\simeq}\ArrayR{n}_k(-,0^{n-i+1})$.
Since $0^{n-i+1}$ is initial in $(\Delta^{\op})^{n-i+1}$, \lk{proposition.14.5.13}{Proposition\nobreakspace 14.5.13\null } and \lk{section*.1723}{Theorem\nobreakspace 14.5.11\null \nobreakspace\textup{{\textup  {(ii)}}\null }} identify the equivalence above with the extension from $\ArrayR{i-1}_k\simeq\ArrayR{n}_k(-,0^{n-i+1})$ by spatial identities in directions $i,\ldots,n$.
Its inverse restricts to a vertex in each of these directions.
By reducedness (\lk{section*.1707}{Proposition\nobreakspace 14.4.22\null \nobreakspace\textup{{\textup  {(i)}}\null }}), restriction to $m_i=0$ already determines the remaining vertices.
\end{proof}

\section{Multi-generator free generation}\label{sec:arrgen-multi-gen}

The main result of this section, \lk{proposition.14.6.23}{Proposition\nobreakspace 14.6.23\null }, exhibits a reduced $n$-fold Segal space $X$ admitting a moving-slicing resolution as the free extension $N_n(B[\coprod_{r\in R_{\mathrm{at}}}\cA_r])$ of its lower part by top cells.
Its gluing step, \lk{theorem.14.6.8}{Theorem\nobreakspace 14.6.8\null }, shows that Segal equivalences extend along lower ideals of rectangles of a slicing partition.

\begin{definition}[Grid presheaves and block subgrids]
\label{def:arrgen-grid-presheaves}
Let $n\geq1$, and let $S_1,\ldots,S_n$ be nonempty finite linearly ordered sets.
Write $\Box(S_1,\ldots,S_n)\in\Fun((\Delta^{\op})^n,\Spa)$ for the discrete multisimplicial presheaf
\[
  \Box(S_1,\ldots,S_n)_{m_1,\ldots,m_n}=\prod_{i=1}^n\Hom_{\Poset}\bigl([m_i],S_i\bigr).
\]
A \emph{block subgrid} of $\Box(S_1,\ldots,S_n)$ is $\Box(I_1,\ldots,I_n)$ for nonempty order-convex intervals $I_i\subseteq S_i$; it is \emph{proper} if $I_i\subsetneq S_i$ for at least one $i$.
For $1\leq i\leq n$ and $t\in S_i$, the \emph{coordinate face} at $(i,t)$ is the block subgrid $\Box(S_1,\ldots,\{t\},\ldots,S_n)$ replacing $S_i$ by $\{t\}$.
\end{definition}

\begin{definition}[Slicing partitions]
\label{def:arrgen-slicing-grids}
Let $n\geq1$.
\begin{enumerate}[label=\textup{(\arabic*)}]
  \item\ilb{item:arrgen-slicing-grids-binary-trees}
    Let $D=\prod_{i=1}^n[a_i,b_i]\subset\R^n$ ($a_i<b_i$) be a full-dimensional closed coordinate rectangle.
    A \emph{binary slicing tree} $T$ on $D$ is a finite rooted binary tree with root $D$ whose internal nodes $Q=\prod_{i=1}^n[u_i,v_i]$ each carry a coordinate $i\in\{1,\ldots,n\}$ and level $c\in(u_i,v_i)$, splitting $Q$ into children $Q^-=Q\cap\{x_i\leq c\}$ and $Q^+=Q\cap\{x_i\geq c\}$ across its \emph{separator} $S=Q\cap\{x_i=c\}$.
    Write $\Leaf(T)$ for its finite set of terminal full-dimensional rectangles.
  \item\ilb{item:arrgen-slicing-grids-partitions-refinement-order}
    A \emph{slicing partition} $P$ of $D$ is a finite set of full-dimensional closed subrectangles of $D$ (with pairwise disjoint interiors and union $D$) of the form $P=\Leaf(T)$ for at least one binary slicing tree $T$ on $D$.
    A binary slicing tree $T$ with $\Leaf(T)=P$ \emph{presents} $P$.
    Write $P\preceq P'$ if every $L'\in P'$ is contained in some $L\in P$.
    For slicing partitions $P_1,P_2$ of $D$, put
    \[
      P_1\vee P_2=\bigl\{L_1\cap L_2:L_1\in P_1,\ L_2\in P_2,\ \operatorname{int}(L_1\cap L_2)\neq\varnothing\bigr\}.
    \]
\end{enumerate}
On a closed coordinate rectangle of lower dimension, these notions are taken in its free coordinates, and a point carries only the one-node tree.
\end{definition}

A slicing partition is defined as its set of leaves, so that refinement does not depend on a presenting tree.

\begin{construction}[Clipped slicing trees]
\label{con:arrgen-clipped-tree}
Let $T$ be a binary slicing tree on a full-dimensional closed rectangle $D\subset\R^n$ (\lk{section*.1731}{Definition\nobreakspace 14.6.2\null \nobreakspace\textup{{\textup  {(1)}}\null }}), and let $C\subseteq D$ be a full-dimensional closed coordinate subrectangle.
Define the \emph{clipped slicing tree} $T|_C$ on $C$ by intersecting every node $Q$ of $T$ with $C$, discarding every node $Q\cap C$ with empty interior, and contracting every remaining internal node that has only one surviving child (keeping only those separators $(Q,i,c)$ of $T$ for which $\min_i(Q\cap C)<c<\max_i(Q\cap C)$).
\end{construction}

\begin{definition}[$P$-rectangles and seed grids]
\label{def:arrgen-seed-grids}
Let $P$ be a slicing partition of a full-dimensional closed rectangle $D\subset\R^n$ (\lk{definition.14.6.2}{Definition\nobreakspace 14.6.2\null }).
A \emph{$P$-rectangle} is a full-dimensional closed coordinate rectangle $C\subseteq D$ that is a union of leaves in $P$; write $\Rect(P)$ for the poset of $P$-rectangles ordered by inclusion.
For each $1\leq i\leq n$, let $V_i(P)\subset\R$ be the finite linearly ordered set of all $i$th endpoint coordinates of leaves in $P$.
For each $C\in\Rect(P)$ and each $1\leq i\leq n$, define
\begin{equations*}[rL]
  S_i^P(C)&=\{\min\nolimits_i C,\max\nolimits_i C\}\cup\Bigl\{t\in V_i(P)\cap(\min\nolimits_i C,\max\nolimits_i C):\\
  &\qquad C\cap\{x_i=t\}\text{ is a union of }x_i\text{-faces of leaves in }P\text{ inside }C\Bigr\}.
\end{equations*}
The \emph{seed grid} of $C$ is the grid presheaf (\lk{definition.14.6.1}{Definition\nobreakspace 14.6.1\null })
\[
  G_P(C)=\Box\bigl(S_1^P(C),\ldots,S_n^P(C)\bigr)\subseteq\Box\bigl(V_1(P),\ldots,V_n(P)\bigr).
\]
\end{definition}

\begin{notation}[Seed unions]
\label{not:arrgen-seed-unions}
Let $P$ be a slicing partition of a full-dimensional closed rectangle $D$, with seed grids $G_P(C)=\Box(S_1^P(C),\ldots,S_n^P(C))$ (\lk{definition.14.6.4}{Definition\nobreakspace 14.6.4\null }).
For $C\in\Rect(P)$, $1\leq i\leq n$, and $t\in S_i^P(C)$, write $G_P(C;i,t)$ for the coordinate face of $G_P(C)$ at $(i,t)$ (\lk{definition.14.6.1}{Definition\nobreakspace 14.6.1\null }), and put
\begin{equations*}[rL]
  \operatorname{Seed}^\partial(P)&=\bigcup_{C,i,t}G_P(C;i,t),
  \qquad
  \operatorname{Seed}(P)=\operatorname{Seed}^\partial(P)\cup\bigcup_{C\in\Rect(P)}G_P(C),\\
  \Box_C&=\Box\bigl(\{\min\nolimits_1 C,\max\nolimits_1 C\},\ldots,\{\min\nolimits_n C,\max\nolimits_n C\}\bigr)\subseteq G_P(C).
\end{equations*}
Call $\operatorname{Seed}(P)$ the \emph{seed union} of $P$ and $\Box_C$ the \emph{corner grid} of $C$.
\end{notation}

\begin{lemma}[Refinement of slicing partitions]
\label{lem:arrgen-slicing-order}
Let $D\subset\R^n$ be a full-dimensional closed coordinate rectangle.
\begin{enumerate}[label=\textup{(\roman*)}]
  \item\ilb{item:arrgen-slicing-order-refinement-partial}
    The relation $\preceq$ of \lk{section*.1732}{Definition\nobreakspace 14.6.2\null \nobreakspace\textup{{\textup  {(2)}}\null }} is a partial order on slicing partitions of $D$.
  \item\ilb{item:arrgen-slicing-order-clipped-trees-produce-least-upper-bounds}
    Let $T_1$ present $P_1$ and let $T_2$ present $P_2$.
    Grafting the clipped slicing tree $T_2|_L$ (\lk{construction.14.6.3}{Construction\nobreakspace 14.6.3\null }) onto each leaf $L$ of $T_1$ gives a binary slicing tree presenting $P_1\vee P_2$, each of whose separators lies in its parent node of $T_1$ or $T_2$, and $P_1\vee P_2$ is the least upper bound of $P_1$ and $P_2$ for $\preceq$.
  \item\ilb{item:arrgen-slicing-order-carrier-grids-grow-refinement}
    If $P\preceq P'$, then $\Rect(P)\subseteq\Rect(P')$, and for every $C\in\Rect(P)$ one has $S_i^P(C)\subseteq S_i^{P'}(C)$ ($1\leq i\leq n$) and $G_P(C)\subseteq G_{P'}(C)$ (\lk{definition.14.6.4}{Definition\nobreakspace 14.6.4\null }).
\end{enumerate}
\end{lemma}
\begin{proof}[prf:arrgen-slicing-order]
\emph{Assertion~\lk{section*.1733}{\textup{{\textup  {(i)}}\null }}.}
Reflexivity and transitivity follow from \lk{section*.1732}{Definition\nobreakspace 14.6.2\null \nobreakspace\textup{{\textup  {(2)}}\null }}.
Suppose $P\preceq P'\preceq P$ and let $L\in P$.
Then $L\subseteq L'\subseteq\widetilde L$ for some $L'\in P'$ and $\widetilde L\in P$.
Since distinct leaves in $P$ have disjoint interiors, $\widetilde L=L$, hence $L=L'\in P'$.
Reversing the roles of $P$ and $P'$ gives $P=P'$.

\emph{Assertion~\lk{section*.1734}{\textup{{\textup  {(ii)}}\null }}.}
For each leaf $L_1\in P_1$, the leaves of $T_2|_{L_1}$ (\lk{construction.14.6.3}{Construction\nobreakspace 14.6.3\null }) are the sets $L_1\cap L_2$ with $L_2\in P_2$ and $\operatorname{int}(L_1\cap L_2)\neq\varnothing$.
Grafting $T_2|_{L_1}$ onto each leaf $L_1$ of $T_1$ therefore yields a binary slicing tree with leaf set $P_1\vee P_2$, and each separator $(Q\cap L_1,i,c)$ of $T_2|_{L_1}$ is contained in the separator $(Q,i,c)$ of $T_2$.
Every $L_1\cap L_2\in P_1\vee P_2$ lies in $L_1$ and in $L_2$, so $P_1,P_2\preceq P_1\vee P_2$.
If $P_1,P_2\preceq P'$ and $L'\in P'$, then $L'\subseteq L_1\cap L_2$ for some $L_s\in P_s$ ($s=1,2$), and $\operatorname{int}(L_1\cap L_2)\supseteq\operatorname{int}(L')\neq\varnothing$; hence $P_1\vee P_2\preceq P'$.

\emph{Assertion~\lk{section*.1735}{\textup{{\textup  {(iii)}}\null }}.}
Let $L\in P$.
Every leaf of $P'$ meeting $\operatorname{int}(L)$ lies in a leaf $\widetilde L\in P$ whose interior meets $\operatorname{int}(L)$, so $\widetilde L=L$.
Since the leaves in $P'$ cover $D$ and $L=\overline{\operatorname{int}L}$, $L$ is the union of the leaves in $P'$ contained in it.
Hence every union of leaves in $P$ is a union of leaves in $P'$, giving $\Rect(P)\subseteq\Rect(P')$.
For the same reason, every $x_i$-face of a leaf in $P$ inside $C\in\Rect(P)$ is a union of $x_i$-faces of leaves in $P'$ inside $C$, and $V_i(P)\subseteq V_i(P')$.
Hence $S_i^P(C)\subseteq S_i^{P'}(C)$ for every $1\leq i\leq n$, and $G_P(C)\subseteq G_{P'}(C)$.
\end{proof}

\begin{lemma}[Unions of subpresheaves are colimits]
\label{lem:arrgen-union-colimit}
Let $\cE$ be a small category, let $G\colon\cE\to\Set$ be a functor, and let $(B_\alpha)_{\alpha\in A}$ be a finite family of subfunctors of $G$.
Then $\bigcup_{\alpha\in A}B_\alpha$ is the colimit in $\Fun(\cE,\Spa)$ of the diagram $J\mapsto\bigcap_{\alpha\in J}B_\alpha$ of inclusions, indexed by the nonempty subsets $J\subseteq A$ ordered by reverse inclusion.
\end{lemma}
\begin{proof}[prf:arrgen-union-colimit]
Colimits in $\Fun(\cE,\Spa)$ are computed objectwise.
At an object $e\in\cE$, the diagram is the coproduct, over $x\in\bigcup_\alpha B_\alpha(e)$, of the diagrams that are a point at every nonempty $J\subseteq A_x=\{\alpha\in A:x\in B_\alpha(e)\}$ and empty elsewhere.
The colimit of the summand at $x$ is the classifying space of the poset of nonempty subsets of $A_x$ under reverse inclusion, which is contractible because $A_x$ is its initial object.
\end{proof}

\needspace{15\baselineskip}
\begin{theorem}[Extension from a lower ideal of rectangles]
\label{thm:arrgen-rectangular-lower-ideal}
Let $P$ be a slicing partition of a full-dimensional closed rectangle $D\subset\R^n$, with ambient grid $V=\Box(V_1(P),\ldots,V_n(P))$ (\lk{definition.14.6.4}{Definition\nobreakspace 14.6.4\null }) and boundary seed union $\operatorname{Seed}^\partial(P)$ (\lk{notation.14.6.5}{Notation\nobreakspace 14.6.5\null }).
Let $B\subseteq V$ be a subpresheaf such that:
\begin{enumerate}[label=\textup{(\arabic*)}]
  \item\ilb{item:arrgen-rectangular-lower-ideal-degenerate}
    every multisimplex of $B$ is constant in at least one coordinate;
  \item\ilb{item:arrgen-rectangular-lower-ideal-faces}
    $\operatorname{Seed}^\partial(P)\subseteq B$, that is, for every $C\in\Rect(P)$, every $1\leq i\leq n$, and every $t\in S_i^P(C)$, the coordinate face $G_P(C;i,t)$ is contained in $B$.
\end{enumerate}
Let $\cJ\subseteq\Rect(P)$ be a downward-closed subset containing $P$, and put
\[
  L=B\cup\bigcup_{C\in\cJ}G_P(C),
  \qquad
  U=B\cup\bigcup_{C\in\Rect(P)}G_P(C).
\]
Then the inclusion $L\to U$ is a Segal equivalence (\lk{definition.14.2.3}{Definition\nobreakspace 14.2.3\null }).
\end{theorem}
\begin{proof}[prf:arrgen-rectangular-lower-ideal]
We attach the seed grids $G_P(C)$, for $C\in\Rect(P)\setminus\cJ$, one at a time.
List $\Rect(P)\setminus\cJ=\{C_1,\ldots,C_m\}$ in nondecreasing order of the number of leaves in $P$ contained in $C_s$, and set $L_0=L$ and $L_s=L_{s-1}\cup G_P(C_s)$ for $1\leq s\leq m$.

\emph{Step~1: every $C\in\Rect(P)\setminus P$ has some $j\in\{1,\ldots,n\}$ with $\abs{S_j^P(C)}\geq3$.}
Choose a presenting binary slicing tree $T$ of $P$ (\lk{definition.14.6.2}{Definition\nobreakspace 14.6.2\null }).
For every $C\in\Rect(P)\setminus P$, the clipped slicing tree $T|_C$ (\lk{construction.14.6.3}{Construction\nobreakspace 14.6.3\null }) has at least two leaves, so its root separator at $C$ is $C\cap\{x_j=t\}$ for some $j\in\{1,\ldots,n\}$ and $t\in(\min_j C,\max_j C)$.
Because $C\cap\{x_j=t\}$ separates the children of $C$ in $T|_C$, it is a union of $x_j$-faces of leaves in $P$ inside $C$, so $t\in S_j^P(C)$ and hence $\abs{S_j^P(C)}\geq3$.

\emph{Step~2: for each $1\leq s\leq m$, $G_P(C_s)\cap L_{s-1}$ is the union of all proper block subgrids of $G_P(C_s)$.}
Fix $1\leq s\leq m$.
Every block subgrid of $G_P(C_s)$ that is constant in some coordinate lies in a coordinate face of $G_P(C_s)$, hence in $B\subseteq L_{s-1}$ by~\lk{section*.1739}{\textup{{\textup  {(2)}}\null }}.
Every full-dimensional proper block subgrid of $G_P(C_s)$ spans a proper closed subrectangle $Q\subsetneq C_s$ bounded by hyperplanes from $S_i^P(C_s)$.
Each separator in $S_i^P(C_s)$ is a union of leaf faces in $C_s$.
Hence $Q\in\Rect(P)$ contains strictly fewer leaves of $P$ than $C_s$, so $Q\in\cJ\cup\{C_1,\ldots,C_{s-1}\}$.
Moreover, $S_i^P(C_s)\cap[\min_i Q,\max_i Q]\subseteq S_i^P(Q)$ for every $1\leq i\leq n$, so the block subgrid lies in $G_P(Q)\subseteq L_{s-1}$.

Conversely, for every $C'\in\cJ\cup\{C_1,\ldots,C_{s-1}\}$, set $W_i=S_i^P(C_s)\cap S_i^P(C')$, so $G_P(C_s)\cap G_P(C')=\Box(W_1,\ldots,W_n)$ (empty if some $W_i=\varnothing$).
When every $W_i$ is nonempty, the intervals $[\min W_i,\max W_i]\cap S_i^P(C_s)$ span a block subgrid of $G_P(C_s)$ containing $G_P(C_s)\cap G_P(C')$.
This block subgrid is proper because $C_s\not\subseteq C'$ by downward closure of $\cJ$ and the leaf-cardinality ordering.
By~\lk{section*.1738}{\textup{{\textup  {(1)}}\null }}, every multisimplex of $G_P(C_s)\cap B$ is constant in some coordinate, hence lies in a coordinate face of $G_P(C_s)$, which is a proper block subgrid.
Thus $G_P(C_s)\cap L_{s-1}$ equals the union of all proper block subgrids of $G_P(C_s)$.

\emph{Step~3: $G_P(C_s)\cap L_{s-1}\to G_P(C_s)$ is a Segal equivalence.}
Write $G=G_P(C_s)\cong\Box([m_1],\ldots,[m_n])$, choose $j$ with $m_j\geq2$ by Step~1, and let $S\subseteq G$ be the union of the $m_j$ edge blocks $\Box([m_1],\ldots,\{\ell-1,\ell\},\ldots,[m_n])$ ($1\leq\ell\leq m_j$).
Each edge block is proper, so $S$ is contained in the union $K=\bigcup_{\alpha\in A}B_\alpha$ of all proper block subgrids $B_\alpha$ of $G$, which is $G\cap L_{s-1}$ by Step~2.
By \lk{lemma.14.6.7}{Lemma\nobreakspace 14.6.7\null }, $K$ and $S=\bigcup_{\alpha\in A}(B_\alpha\cap S)$ are the colimits in $\Fun((\Delta^{\op})^n,\Spa)$, over the nonempty subsets $J\subseteq A$ ordered by reverse inclusion, of $D_J=\bigcap_{\alpha\in J}B_\alpha$ and of $D_J\cap S$.
For each such $J$, either $D_J=\varnothing$, or $D_J$ is a block subgrid and $D_J\cap S$ is its direction-$j$ spine (equal to $D_J$ if the $j$th interval of $D_J$ has length at most~$1$).
For every $n$-fold Segal space $X$, the direction-$j$ Segal condition gives $\Map(D_J,X)\xrightarrow{\simeq}\Map(D_J\cap S,X)$ for every $J$, hence $\Map(K,X)\xrightarrow{\simeq}\Map(S,X)$, and also $\Map(G,X)\xrightarrow{\simeq}\Map(S,X)$.
By two-out-of-three, $\Map(G,X)\to\Map(K,X)$ is an equivalence, so $K\to G$ is a Segal equivalence (\lk{definition.14.2.3}{Definition\nobreakspace 14.2.3\null }).

\emph{Step~4: $L_{s-1}\to L_s$ is a Segal equivalence.}
Since $L_s=L_{s-1}\cup G_P(C_s)$ is the pushout of $L_{s-1}\leftarrow G_P(C_s)\cap L_{s-1}\to G_P(C_s)$ along a levelwise monomorphism in $\Fun((\Delta^{\op})^n,\Spa)$, the inclusion $L_{s-1}\to L_s$ is a Segal equivalence.
Induction on $s=1,\ldots,m$ shows that $L=L_0\to L_m=U$ is a Segal equivalence.
\end{proof}

\begin{hypothesis}[Threshold-one part]
\label{hyp:arrgen-threshold-one-part}
Let $n\geq1$, let $X\in\Seg_n$ be a reduced $n$-fold Segal space, let $B\in\Free_{n-1}$, let $X^{\geq1}\to X$ be a morphism in $\Seg_n$, and let $i_X\colon N_n B\to X$ be a morphism in $\Seg_n$.
Assume:
\begin{enumerate}[label=\textup{(\arabic*)}]
  \item\ilb{item:arrgen-threshold-one-part-zero-spatial-indices}
    $X^{\geq1}\to X$ is a levelwise union of path components, and $X^{\geq1}(m)\xrightarrow{\simeq}X(m)$ is an equivalence whenever some $m_i=0$;
  \item\ilb{item:arrgen-threshold-one-part-factorization-lower}
    the morphism $i_X\colon N_n B\to X$ factors as an equivalence $N_n B\xrightarrow{\simeq}X^{\geq1}$ followed by $X^{\geq1}\to X$.
\end{enumerate}
\end{hypothesis}

\begin{lemma}[Attaching map from the threshold-one part]
\label{lem:arrgen-threshold-one-attaching}
Assume \lk{hypothesis.14.6.9}{Hypothesis\nobreakspace 14.6.9\null }.
Then $i_X\colon N_n B\to X$ factors as an equivalence $N_n B\xrightarrow{\simeq}\operatorname{Low}(X)$ followed by $\operatorname{low}_X\colon\operatorname{Low}(X)\to X$ (\lk{notation.14.5.1}{Notation\nobreakspace 14.5.1\null }).
Consequently, for every space $\cA\in\Spa$ and every map $\cA\to X(1^n)$, boundary restriction (\lk{section*.1713}{Lemma\nobreakspace 14.5.3\null \nobreakspace\textup{{\textup  {(ii)}}\null }}) induces a canonical attaching map $\partial\colon\cA\to\Map(\partial c_n,B)$ and an evaluation morphism
\[
  \ev\colon N_n(B[\cA])\longrightarrow X
  \qquad\text{in }\Seg_n
\]
(\lk{theorem.2.3.22}{Theorem\nobreakspace 2.3.22\null }, \lk{proposition.A.5.5}{Proposition\nobreakspace A.5.5\null }, \lk{theorem.A.3.6}{Theorem\nobreakspace A.3.6\null }).
\end{lemma}
\begin{proof}[prf:arrgen-threshold-one-attaching]
By \lk{section*.54}{Proposition\nobreakspace 1.1.24\null \nobreakspace\textup{{\textup  {(i)}}\null }}, $N_n B=\const_n(N_{n-1}B)$.
By the adjunction $\const_n\dashv\ev_{[0]}$, the map $i_X\colon\const_n(N_{n-1}B)\to X$ factors through $\operatorname{low}_X\colon\operatorname{Low}(X)\to X$, where $\operatorname{Low}(X)=\const_n(X(-,0))$, via $\const_n(i_X(-,0))\colon N_n B\to\operatorname{Low}(X)$.
By \lk{hypothesis.14.6.9}{Hypothesis\nobreakspace 14.6.9\null }\lk{section*.1741}{\textup{{\textup  {(1)}}\null }}--\lk{section*.1742}{\textup{{\textup  {(2)}}\null }}, $i_X(-,0)$ factors as the composite of equivalences $N_n B(-,0)\to X^{\geq1}(-,0)\to X(-,0)$, so $i_X(-,0)$ and hence $N_n B\to\operatorname{Low}(X)$ are equivalences.
Therefore
\[
  \Map\bigl(N_n\partial c_n,\operatorname{Low}(X)\bigr)
  \simeq\Map(N_n\partial c_n,N_n B)
  \simeq\Map(\partial c_n,B)
\]
(\lk{theorem.A.3.6}{Theorem\nobreakspace A.3.6\null }), so \lk{section*.1713}{Lemma\nobreakspace 14.5.3\null \nobreakspace\textup{{\textup  {(ii)}}\null }} supplies $\partial\colon\cA\to\Map(\partial c_n,B)$ and \lk{theorem.2.3.22}{Theorem\nobreakspace 2.3.22\null } together with \lk{proposition.A.5.5}{Proposition\nobreakspace A.5.5\null } supplies $\ev\colon N_n(B[\cA])\to X$.
\end{proof}

\begin{lemma}[Free attachment from a section on injective multi-indices]
\label{lem:arrgen-section-on-attachments}
Assume \lk{hypothesis.14.6.9}{Hypothesis\nobreakspace 14.6.9\null }.
Let $\cA\to X(1^n)$ be a map that restricts to an equivalence $\cA\xrightarrow{\simeq}\cK$ onto a union of path components $\cK\subseteq X(1^n)$, and let
\[
  \ev\colon Y=N_n(B[\cA])\longrightarrow X
  \qquad\text{in }\Seg_n
\]
be the induced evaluation morphism of \lk{lemma.14.6.10}{Lemma\nobreakspace 14.6.10\null }.
Write $N_n B\subseteq Y$ for the zero fibre of the attachment grading, a levelwise union of path components (\lk{lemma.2.3.21}{Lemma\nobreakspace 2.3.21\null }, \lk{theorem.2.3.22}{Theorem\nobreakspace 2.3.22\null }, \lk{construction.2.3.6}{Construction\nobreakspace 2.3.6\null }), and $\gamma(\cA)\subseteq Y(1^n)$ for the image of the generator monomorphism $\gamma\colon\cA\to\Map(c_n,B[\cA])\simeq Y(1^n)$ (\lk{section*.192}{Lemma\nobreakspace 2.4.21\null \nobreakspace\textup{{\textup  {(ii)}}\null }}).
Let $v\colon X|_{(\Delta_{\inj}^{\op})^n}\to Y|_{(\Delta_{\inj}^{\op})^n}$ in $\Fun((\Delta_{\inj}^{\op})^n,\Spa)$ satisfy $v(X^{\geq1}|_{(\Delta_{\inj}^{\op})^n})\subseteq(N_n B)|_{(\Delta_{\inj}^{\op})^n}$ and $v(1^n)(\cK)\subseteq\gamma(\cA)$.
If $\ev|_{(\Delta_{\inj}^{\op})^n}\circ v\simeq\id_{X|_{(\Delta_{\inj}^{\op})^n}}$, then $\ev\colon N_n(B[\cA])\xrightarrow{\simeq}X$ is an equivalence in $\Seg_n$.
\end{lemma}
\begin{proof}[prf:arrgen-section-on-attachments]
Let $H\colon\ev|_{(\Delta_{\inj}^{\op})^n}\circ v\simeq\id_{X|_{(\Delta_{\inj}^{\op})^n}}$ be a homotopy in $\Fun((\Delta_{\inj}^{\op})^n,\Spa)$, and write $O=N_n B$.

\emph{Step~1: extension of $v$ and $H$ to $(\Delta^{\op})^n$.}
Because $\ev|_O=i_X\colon O\xrightarrow{\simeq}X^{\geq1}$ is an equivalence in $\Seg_n$ onto a levelwise union of path components of $X$, restricting $H$ to $X^{\geq1}|_{(\Delta_{\inj}^{\op})^n}$ remains in $X^{\geq1}|_{(\Delta_{\inj}^{\op})^n}$ and identifies the restricted morphism $v^{\geq1}\colon X^{\geq1}|_{(\Delta_{\inj}^{\op})^n}\to O|_{(\Delta_{\inj}^{\op})^n}$ with $(\ev|_O)^{-1}|_{(\Delta_{\inj}^{\op})^n}$ in $\Fun((\Delta_{\inj}^{\op})^n,\Spa)$.
Fix $1\leq i\leq n$ and put $\cC_i=\Fun((\Delta_{\inj}^{\op})^n_{\hat i},\Spa)$ (\lk{notation.14.2.4}{Notation\nobreakspace 14.2.4\null }).
The inclusions $j_X\colon X^{\geq1}|_{(\Delta_{\inj}^{\op})^n}\to X|_{(\Delta_{\inj}^{\op})^n}$ and $j_Y\colon O|_{(\Delta_{\inj}^{\op})^n}\to Y|_{(\Delta_{\inj}^{\op})^n}$, as well as $v^{\geq1}\simeq(\ev|_O)^{-1}|_{(\Delta_{\inj}^{\op})^n}$, are restrictions of morphisms in $\Seg_n$, hence are quasi-unital in direction $i$ in $\Cat_{\mathrm{nu}}(\cC_i)$ (\lk{section*.1642}{Lemma\nobreakspace 14.2.7\null \nobreakspace\textup{{\textup  {(ii)}}\null }}).
Since $v\circ j_X\simeq j_Y\circ v^{\geq1}$ is direction-$i$ quasi-unital, in $(\cC_i)_{/(Y|_{m_i=0}\times Y|_{m_i=0})}$ we obtain
\[
  v_1\circ s_0^X\circ(j_X)_0
  \simeq v_1\circ(j_X)_1\circ s_0^{X^{\geq1}}
  \simeq s_0^Y\circ v_0\circ(j_X)_0.
\]
Because $(j_X)_0\colon X^{\geq1}|_{m_i=0}\xrightarrow{\simeq}X|_{m_i=0}$ is an equivalence (\lk{section*.1741}{Hypothesis\nobreakspace 14.6.9\null \nobreakspace\textup{{\textup  {(1)}}\null }}), cancelling $(j_X)_0$ shows that $v$ is quasi-unital in direction $i$ in $\Cat_{\mathrm{nu}}(\cC_i)$ (\lk{section*.1634}{Definition\nobreakspace 14.2.5\null \nobreakspace\textup{{\textup  {(2)}}\null }}).
As $1\leq i\leq n$ was arbitrary, \lk{lemma.14.2.7}{Lemma\nobreakspace 14.2.7\null } places both $v$ and the homotopy $H$ in $\Seg_{\mathrm{qu}}^n(\Spa)$.
Inverting $\Seg_n\xrightarrow{\simeq}\Seg_{\mathrm{qu}}^n(\Spa)$ (\lk{section*.3098}{Proposition\nobreakspace A.4.2\null \nobreakspace\textup{{\textup  {(iii)}}\null }}) lifts $(v,H)$ to $\widehat v\colon X\to Y$ and $\widehat H\colon\ev\circ\widehat v\simeq\id_X$ in $\Seg_n$.
The restriction of $\widehat v$ along $(\Delta_{\inj}^{\op})^n\to(\Delta^{\op})^n$, which is bijective on objects, is homotopic to $v$.
Since $O\subseteq Y$ and $\gamma(\cA)\subseteq Y(1^n)$ are unions of path components in each degree, $\widehat v(X^{\geq1})\subseteq O$ and $\widehat v(1^n)(\cK)\subseteq\gamma(\cA)$.

\emph{Step~2: invertibility of $\widehat v\circ\ev$ and $\ev$.}
By full faithfulness of $N_n$ (\lk{theorem.A.3.6}{Theorem\nobreakspace A.3.6\null }), $\widehat v\circ\ev\colon Y\to Y$ corresponds to an endofunctor $f\colon B[\cA]\to B[\cA]$.
Because $\ev|_O=i_X\colon O\xrightarrow{\simeq}X^{\geq1}$ and $\widehat H|_{X^{\geq1}}$ remains in $X^{\geq1}$, we have $\widehat v|_{X^{\geq1}}\circ\ev|_O\simeq\id_O$, so $f$ restricts to an equivalence $f|_B\colon B\xrightarrow{\simeq}B$.
Likewise, $\ev(1^n)|_{\gamma(\cA)}\colon\gamma(\cA)\xrightarrow{\simeq}\cK$ is an equivalence onto the component union $\cK$, $\widehat H|_{\cK}$ remains in $\cK$, and $\gamma\colon\cA\to Y(1^n)$ is a monomorphism (\lk{section*.192}{Lemma\nobreakspace 2.4.21\null \nobreakspace\textup{{\textup  {(ii)}}\null }}).
Hence $\widehat v(1^n)\circ\ev(1^n)$ restricts to an equivalence on $\gamma(\cA)$, so $f$ induces an equivalence $f_{\cA}\colon\cA\xrightarrow{\simeq}\cA$ on $\cA\simeq\gamma(\cA)$.
Because $\partial c_n\in\Catn{n-1}$ (\lk{section*.71}{Lemma\nobreakspace 1.1.29\null \nobreakspace\textup{{\textup  {(ii)}}\null }}) and $B\xrightarrow{\simeq}(B[\cA])_{\leq n-1}$ (\lk{section*.72}{Lemma\nobreakspace 1.1.29\null \nobreakspace\textup{{\textup  {(iii)}}\null }}, \lk{corollary.2.3.24}{Corollary\nobreakspace 2.3.24\null }), the boundary restriction of $f$ on $\cA\times c_n$ lifts uniquely along $B\to B[\cA]$, exhibiting $f$ as the pushout of the objectwise equivalence of spans
\[
  \dg{156}{192.29506pt}{26.02623pt}{26.47069pt}
\]
Thus $f$ and $\widehat v\circ\ev$ are equivalences, so $\ev$ has right inverse $\widehat v$ and left inverse $(\widehat v\circ\ev)^{-1}\circ\widehat v$, hence is an equivalence.
\end{proof}

\begin{definition}[Moving slicing partitions]
\label{def:arrgen-moving-slicing-partitions}
Let $n\geq1$ and $p\geq0$.
\begin{enumerate}[label=\textup{(\arabic*)}]
  \item\ilb{item:arrgen-moving-slicing-partitions-rectangles}
    A \emph{moving rectangle} over $\Delta^p$ is a family $D(q)=\prod_{i=1}^n[a_i(q),b_i(q)]$, $q\in\Delta^p$, of full-dimensional closed rectangles with PL functions $a_i<b_i$ on $\Delta^p$.
  \item\ilb{item:arrgen-moving-slicing-partitions-binary-trees}
    A \emph{moving slicing tree} $T$ on a moving rectangle $D$ over $\Delta^p$ is a finite rooted binary tree with root $D$ whose internal nodes $Q(q)=\prod_{i=1}^n[u_i(q),v_i(q)]$ each carry a coordinate $i\in\{1,\ldots,n\}$ and a PL level $c\colon\Delta^p\to\R$ with $u_i(q)<c(q)<v_i(q)$ for every $q\in\Delta^p$.
    The children of $Q$ are $Q^-=Q\cap\{x_i\leq c\}$ and $Q^+=Q\cap\{x_i\geq c\}$.
    Its \emph{fibre} at $q\in\Delta^p$ is the slicing partition $T(q)$ of $D(q)$ presented by the binary slicing tree obtained by evaluating all nodes and levels at $q$ (\lk{definition.14.6.2}{Definition\nobreakspace 14.6.2\null }).
    The \emph{levels} of $T$ in coordinate $i$ are $a_i$, $b_i$, and the levels $c$ of the internal nodes carrying coordinate $i$.
  \item\ilb{item:arrgen-moving-slicing-partitions-constant-levels}
    A \emph{moving slicing partition} $P$ of $D$ is the family of fibres $P(q)=T(q)$, $q\in\Delta^p$, of a moving slicing tree $T$, called a \emph{presenting tree} of $P$.
    We say $P$ has \emph{constant levels} if it admits a presenting tree whose levels are constant functions on $\Delta^p$.
    In that case $D$ is constant, and we identify $P$ with the slicing partition $P(q)$ of $D$.
  \item\ilb{item:arrgen-moving-slicing-partitions-pointwise-refinement}
    For moving slicing partitions $P,P'$ of $D$, write $P\preceq P'$ if $P(q)\preceq P'(q)$ for every $q\in\Delta^p$.
  \item\ilb{item:arrgen-moving-slicing-partitions-separated-levels}
    A finite family of moving slicing partitions of $D$ has \emph{separated levels} if its members admit presenting trees such that, in each coordinate $i$, the order and equality relations among all their levels in coordinate $i$ are constant on $\Delta^p$.
\end{enumerate}
\end{definition}

\begin{lemma}[Fibres of a separated moving slicing partition are isomorphic]
\label{lem:arrgen-moving-slicing-data}
Let $P$ be a moving slicing partition of a moving rectangle $D$ over $\Delta^p$ with separated levels (\lk{definition.14.6.12}{Definition\nobreakspace 14.6.12\null }), and let $q,q'\in\Delta^p$.
\begin{enumerate}[label=\textup{(\roman*)}]
  \item\ilb{item:arrgen-moving-slicing-data-homeo}
    Given a presenting tree of $P$ with separated levels, there exists a coordinatewise increasing PL homeomorphism $h\colon\R^n\to\R^n$ satisfying $h(Q(q))=Q(q')$ for every node $Q$ of the tree.
  \item\ilb{item:arrgen-moving-slicing-data-independence}
    The homeomorphism $h$ induces bijections $P(q)\cong P(q')$ and $\Rect(P(q))\cong\Rect(P(q'))$, order-preserving bijections $V_i(P(q))\cong V_i(P(q'))$, and isomorphisms $G_{P(q)}(C)\cong G_{P(q')}(h(C))$, $\operatorname{Seed}(P(q))\cong\operatorname{Seed}(P(q'))$, and $\operatorname{Seed}^\partial(P(q))\cong\operatorname{Seed}^\partial(P(q'))$ (\lk{definition.14.6.4}{Definition\nobreakspace 14.6.4\null }, \lk{notation.14.6.5}{Notation\nobreakspace 14.6.5\null }), all independent of the choice of $h$ and of the presenting tree.
  \item\ilb{item:arrgen-moving-slicing-data-family}
    For a finite family of moving slicing partitions of $D$ with separated levels, there exists a coordinatewise increasing PL homeomorphism $h\colon\R^n\to\R^n$ satisfying~\lk{section*.1750}{\textup{{\textup  {(i)}}\null }} for all members simultaneously, and the induced identifications commute with $\preceq$ and with the inclusions of \lk{section*.1735}{Lemma\nobreakspace 14.6.6\null \nobreakspace\textup{{\textup  {(iii)}}\null }}.
\end{enumerate}
\end{lemma}
\begin{proof}[prf:arrgen-moving-slicing-data]
\emph{Assertion~\lk{section*.1750}{\textup{{\textup  {(i)}}\null }}.}
Fix $1\leq i\leq n$.
Since the order and equality relations among the levels of the presenting tree in coordinate $i$ agree at $q$ and at $q'$, there exists an increasing PL homeomorphism $h_i\colon\R\to\R$ sending each level at $q$ to the same level at $q'$.
Put $h=h_1\times\cdots\times h_n$.
Every node $Q$ is defined by inequalities between coordinates and levels, so $h(Q(q))=Q(q')$.

\emph{Assertion~\lk{section*.1751}{\textup{{\textup  {(ii)}}\null }}.}
The notions of leaf, $P$-rectangle, leaf endpoint, and $x_i$-face of a leaf in \lk{definition.14.6.2}{Definition\nobreakspace 14.6.2\null } and \lk{definition.14.6.4}{Definition\nobreakspace 14.6.4\null } are preserved by coordinatewise increasing homeomorphisms.
Hence $h$ induces the stated bijections, and $h_i$ restricts to an order-preserving bijection $V_i(P(q))\cong V_i(P(q'))$ carrying $S_i^{P(q)}(C)$ onto $S_i^{P(q')}(h(C))$.
These bijections depend only on the values of $h_i$ at the levels, hence not on the choice of $h$.
To check independence of the presenting tree, at every $q''\in\Delta^p$ the values of the levels in coordinate $i$ of every presenting tree form $V_i(P(q''))$, since every level value is a leaf endpoint coordinate and conversely.
Let $g$ be a level of a second presenting tree with separated levels.
The levels of the first tree are pairwise equal or everywhere distinct, so the sets where $g$ equals one of them are closed, disjoint, and cover $\Delta^p$.
Since $\Delta^p$ is connected, $g$ equals a level of the first tree; reversing roles shows both trees have the same levels.

\emph{Assertion~\lk{section*.1752}{\textup{{\textup  {(iii)}}\null }}.}
For a finite family with separated levels, choose each $h_i\colon\R\to\R$ to send every level of every member at $q$ to the same level at $q'$; this exists because the order and equality relations among all levels of the family agree at $q$ and at $q'$.
Then $h=h_1\times\cdots\times h_n$ satisfies~\lk{section*.1750}{\textup{{\textup  {(i)}}\null }} for every member and preserves inclusions of rectangles, hence intertwines $\preceq$ and the inclusions of \lk{section*.1735}{Lemma\nobreakspace 14.6.6\null \nobreakspace\textup{{\textup  {(iii)}}\null }}.
\end{proof}

\begin{lemma}[Joins of moving slicing partitions]
\label{lem:arrgen-moving-joins}
Let $P$ and $P'$ belong to a finite family of moving slicing partitions of a moving rectangle $D$ over $\Delta^p$ with separated levels (\lk{definition.14.6.12}{Definition\nobreakspace 14.6.12\null }), with separated presenting trees $T$ and $T'$.
Grafting the clipped slicing trees $T'|_{L}$ (\lk{construction.14.6.3}{Construction\nobreakspace 14.6.3\null }) onto the leaves $L$ of $T$ fibrewise over $\Delta^p$ defines a moving slicing tree presenting a moving slicing partition $P\vee P'$ with fibres $(P\vee P')(q)=P(q)\vee P'(q)$ for every $q\in\Delta^p$, whose levels are levels of $P$ or of $P'$.
\end{lemma}
\begin{proof}[prf:arrgen-moving-joins]
In \lk{construction.14.6.3}{Construction\nobreakspace 14.6.3\null }, intersecting nodes, discarding branches with empty interior, and contracting nodes with one surviving child are determined solely by the order relations among the levels of $T$ and $T'$.
Because these order relations are constant on $\Delta^p$ (\lk{section*.1749}{Definition\nobreakspace 14.6.12\null \nobreakspace\textup{{\textup  {(5)}}\null }}), the clipped trees at all $q\in\Delta^p$ form a single moving slicing tree whose levels are levels of $T$ or $T'$.
By \lk{section*.1734}{Lemma\nobreakspace 14.6.6\null \nobreakspace\textup{{\textup  {(ii)}}\null }}, its fibre at every $q\in\Delta^p$ has leaf set $P(q)\vee P'(q)$.
\end{proof}

\begin{notation}[Combinatorial data of a moving slicing partition]
\label{not:arrgen-moving-slicing-data}
For a moving slicing partition $P$ with separated levels, write $P$ (for its leaf set), $\Rect(P)$, $G_P(C)$, $\operatorname{Seed}(P)$, and $\operatorname{Seed}^\partial(P)$ for the combinatorial data identified across its fibres by \lk{lemma.14.6.13}{Lemma\nobreakspace 14.6.13\null }.
For a finite family of moving slicing partitions with separated levels, the levels and nodes of a member are those of its separated presenting trees (whose level set is independent of the choice by \lk{section*.1751}{Lemma\nobreakspace 14.6.13\null \nobreakspace\textup{{\textup  {(ii)}}\null }}).
\end{notation}

\begin{hypothesis}[Realized reduced Segal space]
\label{hyp:arrgen-realized-segal}
Let $n\geq1$, let $X\in\Seg_n$ be a reduced $n$-fold Segal space, let $M\colon(\Delta_{\inj}^{\op})^n\to\sSet$ be a Kan-valued functor, and let $\psi\colon\abs{M}\xrightarrow{\simeq}X|_{(\Delta_{\inj}^{\op})^n}$ be an equivalence in $\Fun((\Delta_{\inj}^{\op})^n,\Spa)$.
\end{hypothesis}

\begin{notation}[Degenerate components of top cells]
\label{not:arrgen-degenerate-components}
Assume \lk{hypothesis.14.6.9}{Hypothesis\nobreakspace 14.6.9\null }.
For every $1\leq i\leq n$, write $X^{\geq n-i+1}(1^n)\subseteq X^{\geq1}(1^n)$ for the union of path components in the essential image of the $(n-i+1)$-fold spatial degeneracy $X(1^{i-1}0^{n-i+1})\to X(1^n)$.
\end{notation}

\begin{definition}[Slicing cell diagrams]
\label{def:arrgen-slicing-cell-diagrams}
Let $n\geq1$ and let $M\colon(\Delta_{\inj}^{\op})^n\to\sSet$ be a functor.
A \emph{slicing cell diagram} over $M$ consists of a strict functor $\cR\colon(\Delta_{\inj}^{\op})^n\to\Fun(\Delta^{\op}\times\Delta^{\op},\Set)$ (with external degree $p$ and refinement degree $q$) and a strict augmentation $\varepsilon\colon\cR\to M$ (constant in $q$) such that:
\begin{enumerate}[label=\textup{(\arabic*)}]
  \item\ilb{item:arrgen-slicing-cell-diagrams-cells}
    If some $m_i=0$, then $\cR_{p,q}(m)=M(m)_p$ with $\varepsilon=\id$; elements of $\cR_{p,q}(m)$ in this case are called \emph{zero-root cells}.
    If every $m_i\geq1$, then each \emph{positive-root cell} $a\in\cR_{p,q}(m)$ consists of $x=\varepsilon(a)\in M(m)_p$ together with a chain $P_0\preceq\cdots\preceq P_q$ of moving slicing partitions over $\Delta^p$ with separated levels of a moving rectangle $D_a$, refining a \emph{root grid} of shape $m$ on $D_a$ (a moving rectangular grid on $D_a$ given in each coordinate $i$ by $m_i+1$ strictly ordered PL levels $a_{i,0}<\cdots<a_{i,m_i}$ forming the endpoints of $D_a$ and $m_i-1$ interior levels) (\lk{definition.14.6.12}{Definition\nobreakspace 14.6.12\null }).
    For an injective operator $\alpha=(\theta_1,\ldots,\theta_n)\colon m\to\ell$ with every $\ell_i\geq1$, $\cR(\alpha)(a)$ restricts the chain to the root subrectangle $\prod_{i=1}^n[a_{i,\theta_i(0)},a_{i,\theta_i(\ell_i)}]\subseteq D_a$; external operators $\eta\colon[p']\to[p]$ pull back $x$ and the moving levels along $\abs{\eta}$; refinement operators $\delta\colon[q']\to[q]$ delete or repeat partitions in $P_0\preceq\cdots\preceq P_q$.
  \item\ilb{item:arrgen-slicing-cell-diagrams-category}
    The \emph{cell category} $\operatorname{Cell}(\cR)$ has objects the cells $a\in\cR_{p,q}(m)$ over all $(m,p,q)$, and morphisms $(\alpha,\eta,\delta)\colon a\to b$ (for $\alpha\colon m\to\ell$ in $(\Delta_{\inj}^{\op})^n$, $\eta\colon[p']\to[p]$ in $\Delta$, and $\delta\colon[q']\to[q]$ in $\Delta$) whenever $(\eta,\delta)^*(\cR(\alpha)(a))=b$.
    Assign to each cell $a\in\cR_{p,q}(m)$ the multisimplicial shapes
    \[
      U_a=\operatorname{Seed}(P_q),
      \qquad
      B_a=\operatorname{Seed}^\partial(P_q)
      \qquad(\lk{notation.14.6.15}{Notation\nobreakspace 14.6.15\null })
    \]
    when $a$ is a positive-root cell, and the representable root grid $U_a=B_a=\Delta^{m_1}\boxtimes\cdots\boxtimes\Delta^{m_n}$ when $a$ is a zero-root cell.
    On a positive-root cell $a\in\cR_{p,q}(m)$, the \emph{root multisimplex} $\rho_a\in U_a(m)$ is the tuple of monotone maps $[m_i]\to S_i^{P_q}(D_a)\subseteq V_i(P_q)$ sending $j\mapsto a_{i,j}$ ($0\leq j\leq m_i$); on a zero-root cell $a\in\cR_{p,q}(m)$, $\rho_a\in U_a(m)$ is the canonical identity multisimplex $(\id_{[m_1]},\ldots,\id_{[m_n]})$.
\end{enumerate}
\end{definition}

\begin{lemma}[Shape inclusions on a slicing cell diagram]
\label{lem:arrgen-shape-inclusions}
Let $\varepsilon\colon\cR\to M$ be a slicing cell diagram (\lk{definition.14.6.18}{Definition\nobreakspace 14.6.18\null }).
Every morphism $(\alpha,\eta,\delta)\colon a\to b$ in $\operatorname{Cell}(\cR)$ induces a canonical map $U_b\to U_a$ in $\Fun((\Delta^{\op})^n,\Spa)$, contravariantly functorial in $\operatorname{Cell}(\cR)$, that sends $\rho_b$ to $\alpha^*\rho_a$ and is a levelwise monomorphism whenever $a$ and $b$ are both positive-root cells.
\end{lemma}
\begin{proof}[prf:arrgen-shape-inclusions]
Let $(\alpha,\eta,\delta)\colon a\to b$ be a morphism in $\operatorname{Cell}(\cR)$ with $a\in\cR_{p,q}(m)$ and $b\in\cR_{p',q'}(\ell)$.
If $b$ is a zero-root cell, then $U_b=\Delta^{\ell_1}\boxtimes\cdots\boxtimes\Delta^{\ell_n}$ is representable at $\ell$, so the unique map $U_b\to U_a$ sending $\rho_b$ to $\alpha^*\rho_a\in U_a(\ell)$ is given by the Yoneda lemma.
If $a$ and $b$ are both positive-root cells, then the terminal partition $P'_{q'}$ of $b$ is obtained from $P_{\delta(q')}\preceq P_q$ by pulling back along $\abs{\eta}$ and restricting to the root subrectangle $Q_\alpha\subseteq D_a$.
Since $P_{\delta(q')}$ refines the root grid, $Q_\alpha$ is a union of leaves of $P_{\delta(q')}$, and restriction to $Q_\alpha$ changes neither the leaves inside a rectangle $C\subseteq Q_\alpha$ nor its seed grid (\lk{definition.14.6.4}{Definition\nobreakspace 14.6.4\null }).
By \lk{lemma.14.6.13}{Lemma\nobreakspace 14.6.13\null }, \lk{notation.14.6.15}{Notation\nobreakspace 14.6.15\null }, and \lk{section*.1735}{Lemma\nobreakspace 14.6.6\null \nobreakspace\textup{{\textup  {(iii)}}\null }}, we have canonical inclusions $\operatorname{Seed}(P'_{q'})\subseteq\operatorname{Seed}(P_{\delta(q')})\subseteq\operatorname{Seed}(P_q)$, hence a levelwise monomorphism $U_b\hookrightarrow U_a$ sending $\rho_b$ to $\alpha^*\rho_a$.

At a point of $\abs{\Delta^{p'}}$ and its image in $\abs{\Delta^p}$, the map $U_b\to U_a$ between positive-root cells is the inclusion, in each coordinate, of the set of endpoint values of the leaves of $P'_{q'}$ into that of $P_q$.
These inclusions compose.
For a composite ending at a zero-root cell, the two maps agree on the root multisimplex, hence agree by the Yoneda lemma.
This proves contravariant functoriality on $\operatorname{Cell}(\cR)$.
\end{proof}

\begin{definition}[Lower and atomic leaf types]
\label{def:arrgen-leaf-types}
Let $\varepsilon\colon\cR\to M$ be a slicing cell diagram (\lk{definition.14.6.18}{Definition\nobreakspace 14.6.18\null }), and let $R_{\mathrm{at}}$ be a finite index set.
A \emph{leaf typing} on $\cR$ indexed by $R_{\mathrm{at}}$ assigns to every positive-root cell $a=(x,P_0\preceq\cdots\preceq P_q)$ a partition of the leaf set $P_q$ into a subset of \emph{lower leaves} and pairwise disjoint subsets of \emph{$r$-atomic leaves} ($r\in R_{\mathrm{at}}$).
For each positive-root cell $a=(x,P_0\preceq\cdots\preceq P_q)$, define the lower-rectangle ideal and lower evaluation subshape
\[
  V_a=\bigl\{C\in\Rect(P_q):\text{every leaf of }P_q\text{ contained in }C\text{ is a lower leaf}\bigr\},
  \qquad
  S_a=B_a\cup\bigcup_{C\in V_a}G_{P_q}(C).
\]
For $q\geq1$, a leaf $C\in P_{q-1}$, and a presenting tree $T$ of $P_q$, a \emph{clipped slicing branch} of $P_q$ in $C$ is a root-to-leaf descending path $C=N_0\supset N_1\supset\cdots\supset N_s$ in the clipped slicing tree $T|_C$ (\lk{construction.14.6.3}{Construction\nobreakspace 14.6.3\null }), cut at coordinates $i_1,\ldots,i_s\in\{1,\ldots,n\}$, with sibling complements $N'_{j+1}=\overline{N_j\setminus N_{j+1}}$ ($0\leq j<s$).
\end{definition}

\begin{construction}[Evaluation at the roots]
\label{con:arrgen-root-evaluation}
Let $\varepsilon\colon\cR\to M$ be a slicing cell diagram (\lk{definition.14.6.18}{Definition\nobreakspace 14.6.18\null }).
For $Z\in\Fun((\Delta^{\op})^n,\Spa)$, let
\[
  \operatorname{Shape}_Z,\ \operatorname{Root}_Z\colon\operatorname{Cell}(\cR)\longrightarrow\Spa
\]
be the functors with values
\[
  \operatorname{Shape}_Z(a)=\Map\bigl(\abs{\Delta^p}\times U_a,Z\bigr),
  \qquad
  \operatorname{Root}_Z(a)=\Map\bigl(\abs{\Delta^p},Z(m)\bigr)
  \qquad\bigl(a\in\cR_{p,q}(m)\bigr)
\]
on which a morphism $(\alpha,\eta,\delta)\colon a\to b$ acts by precomposition with $\abs{\eta}\times(U_b\to U_a)$ (\lk{lemma.14.6.19}{Lemma\nobreakspace 14.6.19\null }) and by $f\mapsto Z(\alpha)\circ f\circ\abs{\eta}$.
The \emph{root evaluation} is the natural transformation
\[
  \rho^*\colon\operatorname{Shape}_Z\longrightarrow\operatorname{Root}_Z,
  \qquad
  \phi\longmapsto\phi(-,\rho_a).
\]
For $X$, $M$, and $\psi$ as in \lk{hypothesis.14.6.16}{Hypothesis\nobreakspace 14.6.16\null }, write
\[
  \psi\abs{\varepsilon}=\bigl(\psi\abs{\varepsilon(a)}\bigr)_a\in\lim_{\operatorname{Cell}(\cR)}\operatorname{Root}_X
\]
for the image under $\psi$ of the strict cone of simplices $\varepsilon(a)\colon\Delta^p\to M(m)$.
\end{construction}

\begin{definition}[Moving-slicing resolution]
\label{def:arrgen-moving-slicing-resolution}
Assume \lk{hypothesis.14.6.9}{Hypothesis\nobreakspace 14.6.9\null } and \lk{hypothesis.14.6.16}{Hypothesis\nobreakspace 14.6.16\null }, with $X^{\geq n-i+1}(1^n)$ as in \lk{notation.14.6.17}{Notation\nobreakspace 14.6.17\null }.
Let $R_{\mathrm{at}}$ be a finite index set, and let $(\cK_r)_{r\in R_{\mathrm{at}}}$ be a family of pairwise disjoint unions of path components of $X(1^n)\setminus X^{\geq1}(1^n)$.
Write $M^{\geq1}=\psi^{-1}(X^{\geq1}|_{(\Delta_{\inj}^{\op})^n})\subseteq M$ and $M_r^{\mathrm{at}}=\psi(1^n)^{-1}(\cK_r)\subseteq M(1^n)$ for the unions of the path components that $\psi$ maps into $X^{\geq1}$ and into $\cK_r$.

A \emph{moving-slicing resolution} of $(X,X^{\geq1},(\cK_r)_{r\in R_{\mathrm{at}}})$ over $(M,\psi)$ consists of a slicing cell diagram $\varepsilon\colon\cR\to M$ (\lk{definition.14.6.18}{Definition\nobreakspace 14.6.18\null }) equipped with a leaf typing indexed by $R_{\mathrm{at}}$ (\lk{definition.14.6.20}{Definition\nobreakspace 14.6.20\null }) and \emph{shape evaluations} $g_a\colon\abs{\Delta^p}\times U_a\to X$ in $\Fun((\Delta^{\op})^n,\Spa)$ for all cells $a\in\cR_{p,q}(m)$, satisfying:
\begin{enumerate}[label=\textup{(\arabic*)}]
  \item\ilb{item:arrgen-moving-slicing-resolution-cells-augmentations-resolutions}
    For every $m\in(\Delta_{\inj}^{\op})^n$, the map $\abs{\varepsilon(m)}\colon\abs{\diag\cR(m)}\xrightarrow{\simeq}\abs{M(m)}$ is a weak equivalence.
  \item\ilb{item:arrgen-moving-slicing-resolution-shape-evaluations-category-cells}
    The maps $g_a$ are the components of a point $g\in\lim_{\operatorname{Cell}(\cR)}\operatorname{Shape}_X$ equipped with a path
    \[
      \rho^*g\simeq\psi\abs{\varepsilon}
      \qquad\text{in }\lim_{\operatorname{Cell}(\cR)}\operatorname{Root}_X
      \qquad(\lk{construction.14.6.21}{Construction\nobreakspace 14.6.21\null }).
    \]
  \item\ilb{item:arrgen-moving-slicing-resolution-lower-leaves}
    For every positive-root cell $a=(x,P_0\preceq\cdots\preceq P_q)$, the restriction $g_a|_{\abs{\Delta^p}\times S_a}$ factors through $X^{\geq1}\to X$, and for every $r\in R_{\mathrm{at}}$ and every $r$-atomic leaf $C\in P_q$, $g_a(-,\Box_C)$ takes values in $\cK_r$.
    Over $M^{\geq1}$, every positive-root cell in $\varepsilon^{-1}(M^{\geq1})$ has all leaves lower.
    For each $r\in R_{\mathrm{at}}$, $\varepsilon(1^n)\colon\diag\cR(1^n)\to M(1^n)$ admits a simplicial section over $M_r^{\mathrm{at}}$ whose image consists of constant uncut chains whose sole leaf is $r$-atomic.
  \item\ilb{item:arrgen-moving-slicing-resolution-deletion-compatibility-atomic-clipped-branches}
    Let $a=(x,P_0\preceq\cdots\preceq P_q)$ be a positive-root cell with $q\geq1$.
    Every leaf of $P_q$ contained in a lower leaf of $P_{q-1}$ is a lower leaf, and every $r$-atomic leaf $C\in P_{q-1}$ ($r\in R_{\mathrm{at}}$) admits a clipped slicing branch $C=N_0\supset N_1\supset\cdots\supset N_s$ cut in coordinates $i_1,\ldots,i_s$ such that $N_s\in P_q$ is $r$-atomic and every complement $N'_{j+1}=\overline{N_j\setminus N_{j+1}}$ ($0\leq j<s$) belongs to $V_a$ and satisfies $g_a(-,\Box_{N'_{j+1}})\in X^{\geq n-i_{j+1}+1}(1^n)$.
    Every morphism $(\alpha,\eta,\delta)\colon a\to b$ between positive-root cells with $\delta(q')=q$ (fixing the terminal partition $P_q$) preserves lower and $r$-atomic leaf types.
\end{enumerate}
\end{definition}

\begin{proposition}[Multi-generator free-generation criterion]
\label{prop:arrgen-multi-generator}
Assume \lk{hypothesis.14.6.9}{Hypothesis\nobreakspace 14.6.9\null } and \lk{hypothesis.14.6.16}{Hypothesis\nobreakspace 14.6.16\null }.
Let $R_{\mathrm{at}}$ be a finite index set, and for each $r\in R_{\mathrm{at}}$ let $\cA_r\to X(1^n)$ be a map restricting to an equivalence $\cA_r\xrightarrow{\simeq}\cK_r$ onto a union of path components $\cK_r\subseteq X(1^n)\setminus X^{\geq1}(1^n)$ such that the sets $\cK_r$ are pairwise disjoint.
If $(X,X^{\geq1},(\cK_r)_{r\in R_{\mathrm{at}}})$ admits a moving-slicing resolution (\lk{definition.14.6.22}{Definition\nobreakspace 14.6.22\null }), then the evaluation morphism
\[
  \ev\colon N_n\Bigl(B\Bigl[\coprod_{r\in R_{\mathrm{at}}}\cA_r\Bigr]\Bigr)\xrightarrow{\;\simeq\;}X
\]
of \lk{lemma.14.6.10}{Lemma\nobreakspace 14.6.10\null } is an equivalence in $\Seg_n$.
\end{proposition}
\begin{proof}[prf:arrgen-multi-generator]
Put $\cA=\coprod_{r\in R_{\mathrm{at}}}\cA_r$, $\cK=\coprod_{r\in R_{\mathrm{at}}}\cK_r\subseteq X(1^n)$, $O=N_n B$, and $Y=N_n(B[\cA])$.
By \lk{theorem.2.3.22}{Theorem\nobreakspace 2.3.22\null }, \lk{construction.2.3.6}{Construction\nobreakspace 2.3.6\null }, and \lk{lemma.2.3.21}{Lemma\nobreakspace 2.3.21\null }, $O\to Y$ maps by equivalence onto a levelwise union of path components equal to $Y(m)$ whenever some $m_i=0$, so $\ev(m)\colon Y(m)\xrightarrow{\simeq}X(m)$ whenever some $m_i=0$.
Moreover, the generator monomorphism $\gamma\colon\cA\to Y(1^n)$ (\lk{section*.192}{Lemma\nobreakspace 2.4.21\null \nobreakspace\textup{{\textup  {(ii)}}\null }}) maps onto the pairwise disjoint component union $\coprod_{r\in R_{\mathrm{at}}}\gamma(\cA_r)$ with $\ev\circ\gamma=(\cA\xrightarrow{\simeq}\cK\to X(1^n))$.

Let $g\in\lim_{\operatorname{Cell}(\cR)}\operatorname{Shape}_X$ be the point of \lk{section*.1759}{Definition\nobreakspace 14.6.22\null \nobreakspace\textup{{\textup  {(2)}}\null }}, and form the fibre product
\[
  \Lift=\operatorname{Shape}_Y\times_{\operatorname{Shape}_X}\ast
  \qquad\text{in }\Fun(\operatorname{Cell}(\cR),\Spa)
\]
along $\ev$ and $g$ (\lk{construction.14.6.21}{Construction\nobreakspace 14.6.21\null }).
Its value $\Lift_a$ is the space of pairs $(\phi,h)$ with $\phi\colon\abs{\Delta^p}\times U_a\to Y$ and $h\colon\ev\circ\phi\simeq g_a$.
Set $\cL_a=\Lift_a$ for a zero-root cell.
For a positive-root cell $a=(x,P_0\preceq\cdots\preceq P_q)$, let $\cL_a\subseteq\Lift_a$ be the subspace where:
\begin{enumerate}[label=\textup{(M\arabic*)}]
  \item $\phi|_{\abs{\Delta^p}\times S_a}$ factors through $O\to Y$;
  \item for every $r\in R_{\mathrm{at}}$ and every $r$-atomic leaf $C\in P_q$, $\phi(-,\Box_C)$ takes values in $\gamma(\cA_r)\subseteq Y(1^n)$.
\end{enumerate}
Since $O\to Y$ and $\gamma(\cA_r)\subseteq Y(1^n)$ are unions of path components, so is $\cL_a\subseteq\Lift_a$.

\emph{Step~1: $\cL\subseteq\Lift$ is a subfunctor.}
A morphism $a\to b$ in $\operatorname{Cell}(\cR)$ carries $\cL_a$ into $\cL_b=\Lift_b$ when $b$ is a zero-root cell.
If $b$ is a positive-root cell, then so is $a$.
Every morphism $(\alpha,\eta,\delta)\colon a\to b$ between positive-root cells with $\delta\colon[q']\to[q]$ factors in $\operatorname{Cell}(\cR)$ as $q-\delta(q')$ successive terminal-partition deletions $d_q^{\mathrm{ref}},\ldots,d_{\delta(q')+1}^{\mathrm{ref}}$ followed by a morphism $(\alpha,\eta,\delta')$ fixing the terminal partition ($\delta'(q')=\delta(q')$), so it suffices to check these two cases.

When the terminal partition is fixed, the root subrectangle of $b$ is a union of leaves of $P_q$, and these leaves keep their types (\lk{section*.1761}{Definition\nobreakspace 14.6.22\null \nobreakspace\textup{{\textup  {(4)}}\null }}).
Hence $U_b\to U_a$ maps $S_b$ into $S_a$ and the corner grid of each $r$-atomic leaf of $b$ onto the corner grid of an $r$-atomic leaf of $a$, so~\textup{(M1)} and~\textup{(M2)} are preserved.

When $a\to b$ is the terminal-partition deletion $d_q^{\mathrm{ref}}$ deleting $P_q$ ($q\geq1$), every leaf of $P_q$ contained in a lower leaf of $P_{q-1}$ is lower (\lk{section*.1761}{Definition\nobreakspace 14.6.22\null \nobreakspace\textup{{\textup  {(4)}}\null }}).
Hence $V_b\subseteq V_a$ and $S_b\subseteq S_a$ (\lk{section*.1735}{Lemma\nobreakspace 14.6.6\null \nobreakspace\textup{{\textup  {(iii)}}\null }}), and~\textup{(M1)} is preserved.
For~\textup{(M2)}, take an $r$-atomic leaf $C\in P_{q-1}$ with clipped slicing branch $C=N_0\supset N_1\supset\cdots\supset N_s$ and complements $N'_{j+1}\in V_a$ from \lk{section*.1761}{Definition\nobreakspace 14.6.22\null \nobreakspace\textup{{\textup  {(4)}}\null }}, and evaluate $\phi$ at a fixed point of $\abs{\Delta^p}$.
We show by descending induction on $j$ that $\phi(\Box_{N_j})\in\gamma(\cA_r)$.
The terminal leaf $N_s$ is $r$-atomic in $P_q$, so $\phi(\Box_{N_s})\in\gamma(\cA_r)$ by~\textup{(M2)} on $a$.
Let $0\leq j<s$, assume $z=\phi(\Box_{N_{j+1}})\in\gamma(\cA_r)$, and set $i=i_{j+1}$ and $d=n-i+1\geq1$.
Then $w=\phi(\Box_{N'_{j+1}})\in O(1^n)$ by~\textup{(M1)}, and $i_X(w)\simeq g_a(\Box_{N'_{j+1}})\in X^{\geq d}(1^n)$.
The map $i_X$ commutes with the $d$-fold spatial degeneracy out of $(1^{i-1}0^d)$, where $i_X$ is an equivalence since $d\geq1$ (\lk{hypothesis.14.6.9}{Hypothesis\nobreakspace 14.6.9\null }).
Moreover, $i_X(1^n)\colon O(1^n)\xrightarrow{\simeq}X^{\geq1}(1^n)$ is an equivalence onto a union of path components.
Hence $w$ is joined by a path in $O(1^n)$ to a $d$-fold degeneracy, and so in $Y(1^n)$ to a direction-$i$ degeneracy $s_0y$.

Both children $N_{j+1}$ and $N'_{j+1}$ of $N_j$ are unions of leaves of $P_q$ (\lk{construction.14.6.3}{Construction\nobreakspace 14.6.3\null }), so $G_{P_q}(N_j)\subseteq U_a$ contains the binary $i$-grid of $N_j=N_{j+1}\cup N'_{j+1}$ (\lk{definition.14.6.4}{Definition\nobreakspace 14.6.4\null }).
The value of $\phi$ on this grid is a $2$-simplex $\sigma\in Y(1^{i-1},2,1^{n-i})$ with consecutive edges $w$ and $z$, in one of the two orders, and $d_1\sigma=\phi(\Box_{N_j})$.
By the Segal condition in direction $i$, $\sigma$ is determined by this composable pair.
Moving $w$ along the path to $s_0y$, and then $y$ along the matching path to the endpoint of $z$, joins the pair to the spine of a degeneracy of $z$.
Hence $\phi(\Box_{N_j})=d_1\sigma$ lies in the path component of $z$, and so in $\gamma(\cA_r)$.
At $j=0$ this is~\textup{(M2)} for $C$.

\emph{Step~2: contractibility of $\cL_a$.}
For a zero-root cell $a$, $U_a$ is representable at a multi-index with some $m_i=0$ where $\ev(m)$ is an equivalence, so $\cL_a=\Lift_a\simeq\ast$.

Let $a=(x,P_0\preceq\cdots\preceq P_q)$ be a positive-root cell, and for $W\subseteq U_a$ write $\Lift_a(W)$ for the fibre of $\Map(\abs{\Delta^p}\times W,Y)\to\Map(\abs{\Delta^p}\times W,X)$ over $g_a|_{\abs{\Delta^p}\times W}$.
The set $\cJ_a=V_a\cup\{\text{atomic leaves in }P_q\}\subseteq\Rect(P_q)$ is downward closed and contains $P_q$ (\lk{definition.14.6.20}{Definition\nobreakspace 14.6.20\null }), and the seed grid of a leaf $C$ is its corner grid $\Box_C$.
By \lk{theorem.14.6.8}{Theorem\nobreakspace 14.6.8\null }, the inclusion
\[
  K_a=S_a\cup\bigcup_{r\in R_{\mathrm{at}}}\ \bigcup_{C\text{ $r$-atomic}}\Box_C\longrightarrow U_a
\]
is a Segal equivalence.
Since $X$ and $Y$ are $n$-fold Segal spaces, restriction gives an equivalence $\Lift_a\xrightarrow{\simeq}\Lift_a(K_a)$ (\lk{definition.14.2.3}{Definition\nobreakspace 14.2.3\null }).
Conditions~\textup{(M1)} and~\textup{(M2)} only concern the restrictions to $S_a$ and to the corner grids $\Box_C$, which lie in $K_a$.

For an atomic leaf $C$, let $\partial\Box_C\subseteq B_a$ be the union of the coordinate faces of $\Box_C$.
A multisimplex of $\Box_C$ outside $\partial\Box_C$ takes both endpoint values of $C$ in every coordinate.
It therefore lies neither in $B_a$, nor in $G_{P_q}(C')$ for $C'\in V_a$, nor in the corner grid of another leaf.
Hence $K_a$ is the pushout of $S_a\leftarrow\coprod_C\partial\Box_C\to\coprod_C\Box_C$ in $\Fun((\Delta^{\op})^n,\Spa)$ along a levelwise monomorphism, and
\[
  \cL_a\xrightarrow{\;\simeq\;}
  \cL^{\mathrm{low}}(S_a)
  \mathop{\times}_{\prod_{r,C}\Lift_a(\partial\Box_C)}
  \prod_{r\in R_{\mathrm{at}}}\prod_{C\text{ $r$-atomic}}\cL^{\mathrm{gen}}_r(\Box_C),
\]
where $\cL^{\mathrm{low}}(S_a)\subseteq\Lift_a(S_a)$ and $\cL^{\mathrm{gen}}_r(\Box_C)\subseteq\Lift_a(\Box_C)$ are the subspaces defined by~\textup{(M1)} and~\textup{(M2)}.
By \lk{section*.1760}{Definition\nobreakspace 14.6.22\null \nobreakspace\textup{{\textup  {(3)}}\null }}, they are the fibres of the equivalences
\begin{equations*}[rL]
  \Map(\abs{\Delta^p}\times S_a,O)&\xrightarrow{\;\simeq\;}\Map(\abs{\Delta^p}\times S_a,X^{\geq1}),\\
  \Map(\abs{\Delta^p},\gamma(\cA_r))&\xrightarrow{\;\simeq\;}\Map(\abs{\Delta^p},\cK_r)
\end{equations*}
over $g_a|_{\abs{\Delta^p}\times S_a}$ and $g_a(-,\Box_C)$, hence contractible.
Each intersection of coordinate faces of $\Box_C$ is empty or representable at a multi-index with a zero entry, where $\ev$ is an equivalence.
Since $\partial\Box_C$ is the colimit of these intersections (\lk{lemma.14.6.7}{Lemma\nobreakspace 14.6.7\null }), $\Lift_a(\partial\Box_C)\simeq\ast$.
Hence $\cL_a\simeq\ast$ for every $a\in\operatorname{Cell}(\cR)$.

\emph{Step~3: assembling the section.}
By Step~2, $\lim_{\operatorname{Cell}(\cR)}\cL\simeq\ast$.
A point of this limit consists of $\phi\in\lim_{\operatorname{Cell}(\cR)}\operatorname{Shape}_Y$ and a path $\ev\circ\phi\simeq g$.
Root evaluation followed by the path of \lk{section*.1759}{Definition\nobreakspace 14.6.22\null \nobreakspace\textup{{\textup  {(2)}}\null }} gives
\[
  \ev\circ\rho^*\phi\simeq\rho^*g\simeq\psi\abs{\varepsilon}
  \qquad\text{in }\lim_{\operatorname{Cell}(\cR)}\operatorname{Root}_X.
\]
Restrict to the subcategory $\cD\subseteq\operatorname{Cell}(\cR)$ of cells with $p=q$ and morphisms with $\eta=\delta$, whose opposite is the category of elements of $\diag\cR$ (\lk{section*.1756}{Definition\nobreakspace 14.6.18\null \nobreakspace\textup{{\textup  {(2)}}\null }}).
Since $\diag\cR$ is the colimit of the representables over its category of elements (\cite[{Theorem~8.4.2.1, \href{https://kerodon.net/tag/03W2}{Tag\nobreakspace 03W2}}]{Lur18}, \cite[{Definition~8.4.1.15, \href{https://kerodon.net/tag/03VP}{Tag\nobreakspace 03VP}}]{Lur18}), we have
\[
  \Map\bigl(\abs{\diag\cR},Z|_{(\Delta_{\inj}^{\op})^n}\bigr)\simeq\lim_{\cD}\operatorname{Root}_Z
  \qquad\text{for }Z\in\Fun\bigl((\Delta^{\op})^n,\Spa\bigr).
\]
Hence $\rho^*\phi$ yields $v'\colon\abs{\diag\cR}\to Y|_{(\Delta_{\inj}^{\op})^n}$ with $\ev|_{(\Delta_{\inj}^{\op})^n}\circ v'\simeq\psi\abs{\varepsilon}$.
Inverting $\psi\abs{\varepsilon}\colon\abs{\diag\cR}\xrightarrow{\simeq}X|_{(\Delta_{\inj}^{\op})^n}$ (\lk{section*.1758}{Definition\nobreakspace 14.6.22\null \nobreakspace\textup{{\textup  {(1)}}\null }}) gives $v=v'(\psi\abs{\varepsilon})^{-1}\colon X|_{(\Delta_{\inj}^{\op})^n}\to Y|_{(\Delta_{\inj}^{\op})^n}$ with $\ev|_{(\Delta_{\inj}^{\op})^n}\circ v\simeq\id_{X|_{(\Delta_{\inj}^{\op})^n}}$.

It remains to check the two image conditions of \lk{lemma.14.6.11}{Lemma\nobreakspace 14.6.11\null }, which depend only on path components.
By \lk{section*.1760}{Definition\nobreakspace 14.6.22\null \nobreakspace\textup{{\textup  {(3)}}\null }}, every positive-root cell over $M^{\geq1}$ has $D_a\in V_a$, so $\rho_a\in G_{P_q}(D_a)\subseteq S_a$ and~\textup{(M1)} applies to its root.
Since $O(m)=Y(m)$ whenever some $m_i=0$, this gives $v(X^{\geq1}|_{(\Delta_{\inj}^{\op})^n})\subseteq O|_{(\Delta_{\inj}^{\op})^n}$.
Over $M_r^{\mathrm{at}}$, the root of a cell of the uncut section is the corner grid of its sole leaf, which is $r$-atomic, so~\textup{(M2)} gives $v(1^n)(\cK_r)\subseteq\gamma(\cA_r)$, hence $v(1^n)(\cK)\subseteq\gamma(\cA)$.
Applying \lk{lemma.14.6.11}{Lemma\nobreakspace 14.6.11\null } shows that $\ev$ is an equivalence.
\end{proof}

\section{Recognizing atoms}\label{sec:arrgen-atoms}

We define geometric atoms and normal cones and recognize atoms by incidence: intrinsic normal cones on transverse nodes are characterized by incidence of their closed skeleta (\lk{theorem.14.7.19}{Theorem\nobreakspace 14.7.19\null }).
The family version is \lk{corollary.14.7.20}{Corollary\nobreakspace 14.7.20\null }, and \lk{proposition.14.7.21}{Proposition\nobreakspace 14.7.21\null } identifies the components of the space of atomic families.

\begin{construction}[Closed radial cone]
\label{con:arrgen-closed-radial-cone}
Let $n\geq1$, let $\mathcal A$ be a partition of $\partial D^n$, and write $r=\norm{x}_\infty$ on $D^n$.
The \emph{closed radial cone} $\overline\Cone_{D^n}(\mathcal A)$ on $D^n$ is the partition of $D^n$ with pieces $\{0\}$, the radial sets $\{x\in\mathring D^n\setminus\{0\}:x/r\in U\}$ for $U\in\mathcal A$, and, on $\partial D^n=\{r=1\}$, the connected components of the intersections of the members of $\mathcal A$ with the signed open faces of $\partial D^n$.
For a full-dimensional closed rectangle $Q\subset\R^n$ and a partition $\mathcal A$ of $\partial Q$, write $\overline\Cone_Q(\mathcal A)$ for the closed radial cone transported along the ordered affine identification $Q\cong D^n$ (\lk{convention.14.3.3}{Convention\nobreakspace 14.3.3\null }).
\end{construction}

\begin{definition}[Geometric atoms]
\label{def:arrgen-geometric-atoms}
Let $n\geq0$.
A compact pasting diagram $Y\in\Past(\FlagR{n})$ (\lk{definition.13.6.2}{Definition\nobreakspace 13.6.2\null }) is a \emph{geometric $n$-atom}, or \emph{geometric atom}, if $Y$ has a unique $0$-dimensional stratum $\{o\}$ and, for every stratum $S$ of $Y$, $o$ lies in the closure $\overline S$ of $S$ in $\R^n$.
For a parameter polytope $K$ (\lk{definition.11.2.39}{Definition\nobreakspace 11.2.39\null }), a compact pasting family $E\in\Past(\FlagR{n}\times K)$ is a \emph{family of geometric $n$-atoms over $K$} if, for every $q\in K$, the fibre $E_q\in\Past(\FlagR{n})$ is a geometric $n$-atom.
\end{definition}

\begin{definition}[Atomic families]
\label{def:arrgen-atomic-families}
Let $n\geq1$ and $k\geq0$.
Write $\Cone^{\mathrm{nor}}_n\subseteq\Norm_{n,0}$ for the simplicial subset of simplices whose vertex fibres are normal models of geometric $n$-atoms (\lk{definition.14.7.2}{Definition\nobreakspace 14.7.2\null }, \lk{theorem.13.8.11}{Theorem\nobreakspace 13.8.11\null }), and set
\[
  (\Norm_{n,k})_{\mathrm{atom}}=(e_0^*)^{-1}\bigl(\Cone^{\mathrm{nor}}_n\bigr)\subseteq\Norm_{n,k}.
\]
For a parameter polytope $K$, a compact pasting family $E\in\Past(\FlagR{n}\times\DSt{k}\times K)$ is \emph{atomic} if its initial-vertex restriction $e_0^*E\in\Past(\FlagR{n}\times K)$ is a family of geometric $n$-atoms over $K$.
The \emph{space of atomic families} in degree~$k$, denoted $(\PastR{n}_k)_{\mathrm{atom}}\subseteq\PastR{n}_k$, is the union of the path components of $\PastR{n}_k$ spanned, over all $p\geq0$, by atomic families over $\Delta^p$.
\end{definition}

\begin{notation}[Closed relative skeleta]
\label{not:arrgen-relative-skeleta}
Let $n\geq1$, $k\geq0$, let $K$ be a parameter polytope, let $Q\subseteq\R^n$ be a full-dimensional closed rectangle or a product of open intervals, and let $\mathcal E$ be a substratification of $Q\times\DSt{k}\times K$.
For $0\leq d\leq n$, the \emph{closed relative-$d$ skeleton} of $\mathcal E$ is
\[
  Z_d^{\mathrm{rel}}(\mathcal E)
  =\bigcup\bigl\{\overline A:A\text{ is a spatial-interior stratum of }\mathcal E\text{ of relative spatial dimension at most }d\bigr\},
\]
where relative spatial dimensions are taken over the rows $\Row_j^k\times K$ (\lk{definition.13.2.13}{Definition\nobreakspace 13.2.13\null }).
For $k=0$, the relative spatial dimension of $A$ is $\dim A-\dim K$; when moreover $K=\{\bullet\}$, write $Z_d(\mathcal E)=Z_d^{\mathrm{rel}}(\mathcal E)$ for the \emph{closed $d$-skeleton} of $\mathcal E$.
A subset $S\subseteq Q$ \emph{avoids} $Z_d^{\mathrm{rel}}(\mathcal E)$ over $K_0\subseteq K$ if $(S\times\DSt{k}\times K_0)\cap Z_d^{\mathrm{rel}}(\mathcal E)=\varnothing$.
\end{notation}

\begin{definition}[Transverse separators and slicing partitions]
\label{def:arrgen-transverse-cuts}
Let $n\geq1$ and let $D=\prod_{i=1}^n[a_i,b_i]\subset\R^n$ ($a_i<b_i$) be a full-dimensional closed rectangle (\lk{convention.14.3.3}{Convention\nobreakspace 14.3.3\null }).
\begin{enumerate}[label=\textup{(\arabic*)}]
  \item\ilb{item:arrgen-transverse-cuts-closed-skeleta-separators}
    Let $E\in\Norm_{n,0,0}$ on $D$, and let $Q=\prod_{j=1}^n[u_j,v_j]\subseteq D$ be a node of a binary slicing tree on $D$ (\lk{section*.1731}{Definition\nobreakspace 14.6.2\null \nobreakspace\textup{{\textup  {(1)}}\null }}).
    For $0\leq d\leq n$, write $Z_d(E\|_Q)$ for the union of the closures in $Q$ of the strata of $E|_{\operatorname{int}Q}$ of dimension at most $d$, which is the closed $d$-skeleton of \lk{notation.14.7.4}{Notation\nobreakspace 14.7.4\null } whenever $E\|_Q$ (\lk{notation.14.3.4}{Notation\nobreakspace 14.3.4\null }) is a substratification.
    A separator $(Q,i,c)$ ($u_i<c<v_i$) is \emph{transverse} for $E$ if the closed hyperplane piece $Q\cap\{x_i=c\}$, including its boundary in $\partial Q$, satisfies
    \[
      \bigl(Q\cap\{x_i=c\}\bigr)\cap Z_{n-i}(E\|_Q)=\varnothing.
    \]
    A binary slicing tree $T$ on $D$ is \emph{transverse} for $E$ if every internal separator of $T$ is transverse for $E$.
    A slicing partition $P$ of $D$ is \emph{transverse} for $E$ if it is presented by at least one transverse binary slicing tree for $E$.
  \item\ilb{item:arrgen-strong-carrier-systems-transversality-separators-directed-families}
    For $k\geq0$, $0\leq r\leq n$, a parameter polytope $K$, $E\in\Norm^{\geq r}_{n,k}(K)$ on $D$, and $K_0\subseteq K$, a separator $S=Q\cap\{x_i=c\}$ is \emph{transverse on the directed family} $E$ over $K_0$ if, for every $0\leq j\leq k$, every stratum of $E^{\mathrm{unm}}$ (\lk{construction.14.3.7}{Construction\nobreakspace 14.3.7\null }) over the row $\Row_j^k\times K$ meeting $S\times\Row_j^k\times K_0$ has relative spatial dimension at least $n-i+1$ (\lk{definition.13.2.13}{Definition\nobreakspace 13.2.13\null }).
\end{enumerate}
\end{definition}

\begin{lemma}[Skeleta of smaller rectangles]
\label{lem:arrgen-child-skeleta}
Let $n\geq1$, let $E\in\Norm_{n,0,0}$ on a full-dimensional closed rectangle $D\subset\R^n$, and let $Q'\subseteq Q$ be nodes of binary slicing trees on $D$.
Then $Z_d(E\|_{Q'})\subseteq Z_d(E\|_Q)\cap Q'$ for every $0\leq d\leq n$ (\lk{section*.1763}{Definition\nobreakspace 14.7.5\null \nobreakspace\textup{{\textup  {(1)}}\null }}).
\end{lemma}
\begin{proof}[prf:arrgen-child-skeleta]
Every stratum of $E|_{\operatorname{int}Q'}$ is contained in a stratum of $E|_{\operatorname{int}Q}$.
Both are open in the same stratum of $E$, so they have the same dimension (\lk{section*.1296}{Proposition\nobreakspace 11.2.31\null \nobreakspace\textup{{\textup  {(i)}}\null }}).
Taking closures in $Q$ proves the inclusion.
\end{proof}

\begin{hypothesis}[Transverse nodes]
\label{hyp:arrgen-transverse-node}
Let $n\geq1$, let $D=\prod_{i=1}^n[a_i,b_i]\subset\R^n$ be a full-dimensional closed rectangle, let $E\in\Norm_{n,0,0}$ on $D$, and let $Q\subseteq D$ be a node of a transverse binary slicing tree $T$ for $E$ (\lk{definition.14.7.5}{Definition\nobreakspace 14.7.5\null }).
\end{hypothesis}

\begin{definition}[Corner-product charts]
\label{def:arrgen-corner-product-charts}
Let $Q\subset\R^n$ be a full-dimensional closed coordinate rectangle, let $F$ be a partition of $Q$ refining the open coordinate faces of $Q$, and let $x_0\in\partial Q$ have nonempty active boundary coordinate set $J=\{j\in\{1,\ldots,n\}:x_{0,j}\in\{\min_j Q,\max_j Q\}\}$.
A \emph{corner-product chart} for $F$ at $x_0$ is a stratified PL isomorphism
\[
  \Cone(L)\times V_{\mathrm{tan}}\times[0,\varepsilon)_{\mathrm{st}}^J\xrightarrow{\;\cong\;}F|_W
\]
onto an open neighbourhood $W\subseteq Q$ of $x_0$, where $L\in\PLStrat$ is compact, $V_{\mathrm{tan}}$ is a nonempty open Euclidean ball (representing the tangential coordinates along the face stratum through $x_0$), $\varepsilon>0$, and the chart sends $\{0\}\times V_{\mathrm{tan}}\times\{0\}^J$ onto the intersection of $W$ with the stratum of $F$ through $x_0$.
\end{definition}

\begin{lemma}[Transverse restrictions admit corner-product charts]
\label{lem:arrgen-corner-product-charts}
Let $E$, $D$ and $Q$ be as in \lk{hypothesis.14.7.7}{Hypothesis\nobreakspace 14.7.7\null }.
\begin{enumerate}[label=\textup{(\roman*)}]
  \item\ilb{item:arrgen-corner-product-charts-unmarked}
    The unmarked continuation $E^{\mathrm{unm}}$ (\lk{construction.14.3.7}{Construction\nobreakspace 14.3.7\null }) is a coordinate-flag row germ (\lk{definition.13.4.5}{Definition\nobreakspace 13.4.5\null }), and $E\|_Q=E^{\mathrm{unm}}\|_Q$.
  \item\ilb{item:arrgen-finite-tail-fibres-corner-product-charts-after-restriction}
    We have $E\|_Q\in\PLStrat$.
    Around every $x_0\in\partial Q$ with active boundary coordinate set $J\neq\varnothing$, the stratum of $E^{\mathrm{unm}}$ through $x_0$ has dimension $e\geq n-\min J+1$, so that $J\subseteq\{n-e+1,\ldots,n\}$, and restricting its ambient row chart to $Q$ yields a corner-product chart $\Cone(L)\times V_{\mathrm{tan}}\times[0,\varepsilon)_{\mathrm{st}}^J$ (\lk{definition.14.7.8}{Definition\nobreakspace 14.7.8\null }).
  \item\ilb{item:arrgen-corner-product-charts-skeleta}
    For every $0\leq d\leq n$, we have $Z_d(E\|_Q)=(E^{\mathrm{unm}})^{\leq d}\cap Q=Z_d(E)\cap Q$ (\lk{notation.14.7.4}{Notation\nobreakspace 14.7.4\null }).
\end{enumerate}
\end{lemma}
\begin{proof}[prf:arrgen-corner-product-charts]
Write $\mathcal U=E^{\mathrm{unm}}$.

\emph{Assertion~\lk{section*.1766}{\textup{{\textup  {(i)}}\null }}.}
The collar stretch pulls $E^\circ$ back to a flagged-stratified partition of $\R^n$ (\lk{definition.13.8.7}{Definition\nobreakspace 13.8.7\null }, \lk{proposition.13.5.3}{Proposition\nobreakspace 13.5.3\null }, \lk{lemma.13.5.4}{Lemma\nobreakspace 13.5.4\null }), so its open restriction $\mathcal U$ is a coordinate-flag row germ (\lk{section*.1467}{Lemma\nobreakspace 13.4.45\null \nobreakspace\textup{{\textup  {(ii)}}\null }}).
On each open face of $D$, the stretch replaces the zero collar depths by fixed positive depths and moves the remaining coordinates only within their collars.
By the normal collar products (\lk{lemma.13.8.8}{Lemma\nobreakspace 13.8.8\null }), $E$ is the face-refined restriction of $\mathcal U$ to $D$.
Each open face of $Q$ lies in an open face of $D$, and component restrictions compose (\lk{section*.1381}{Lemma\nobreakspace 13.3.3\null \nobreakspace\textup{{\textup  {(i)}}\null }}), so $E\|_Q=\mathcal U\|_Q$ (\lk{notation.14.3.4}{Notation\nobreakspace 14.3.4\null }).

\emph{Assertions~\lk{section*.1767}{\textup{{\textup  {(ii)}}\null }}--\lk{section*.1768}{\textup{{\textup  {(iii)}}\null }}.}
We prove both assertions simultaneously by induction on the depth of $Q$, proving the ambient skeletal identity at every node.

Let $x\in\partial Q$ have active boundary coordinate set $J$, and let $A$ be the stratum of $\mathcal U$ through $x$, of dimension $e$.
For every $i\in J$, if $x$ is on an exterior face of $D$ in coordinate $i$, then $e\geq n-i+1$ by the normal collar product and its face threshold (\lk{section*.1542}{Proposition\nobreakspace 13.8.13\null \nobreakspace\textup{{\textup  {(ii)}}\null }}, \lk{section*.1510}{Lemma\nobreakspace 13.6.6\null \nobreakspace\textup{{\textup  {(iii)}}\null }}).
Otherwise $x$ belongs to an ancestor separator $(Q',i,x_i)$, and transversality at that separator together with $Z_{n-i}(E\|_{Q'})=\mathcal U^{\leq n-i}\cap Q'$ gives $e\geq n-i+1$ (\lk{section*.1763}{Definition\nobreakspace 14.7.5\null \nobreakspace\textup{{\textup  {(1)}}\null }}).
At the root only the exterior-face case occurs.
Consequently $J\subseteq\{n-e+1,\ldots,n\}$.
In a row chart of $\mathcal U$ at $x$ (\lk{lemma.13.2.20}{Lemma\nobreakspace 13.2.20\null }, \lk{definition.13.2.16}{Definition\nobreakspace 13.2.16\null }), shrink the base to a product box in the last $e$ coordinates and shrink the cone neighbourhood so that all inactive inequalities of $Q$ are strict.
The truncated cone factor $\Cone_{<\eta}(L)$ is identified with $\Cone(L)$ by the label-preserving isomorphism $\operatorname{sh}_\eta$ of \lk{lemma.11.2.24}{Lemma\nobreakspace 11.2.24\null }, for a triangulation of $L$ compatible with its strata.
The active inequalities restrict the base factors in $J$ to one-sided intervals, marked at their end faces.
Shrinking the remaining base coordinates to a small open ball gives the required corner-product chart.
At interior points the ambient chart is unchanged.
Cutting a compatible geometric triangulation of $\mathcal U$ by the coordinate hyperplanes of the faces of $Q$, then subdividing the resulting cells, produces a triangulation compatible with $E\|_Q$ (\lk{lemma.11.1.15}{Lemma\nobreakspace 11.1.15\null }, \lk{section*.1240}{Lemma\nobreakspace 11.1.13\null \nobreakspace\textup{{\textup  {(i)}}\null }}, \lk{proposition.A.11.5}{Proposition\nobreakspace A.11.5\null }, \lk{proposition.A.11.13}{Proposition\nobreakspace A.11.13\null }).
Hence the charts give $E\|_Q\in\PLStrat$ (\lk{proposition.11.4.3}{Proposition\nobreakspace 11.4.3\null }, \lk{section*.1325}{Lemma\nobreakspace 11.4.8\null \nobreakspace\textup{{\textup  {(i)}}\null }}, \lk{lemma.11.3.11}{Lemma\nobreakspace 11.3.11\null }).

Every spatial-interior stratum $S$ of $E\|_Q$ is a connected component of the intersection of an ambient stratum with $\operatorname{int}(Q)$, hence has its ambient stratum's dimension. The ambient skeleta are closed (\lk{lemma.13.4.46}{Lemma\nobreakspace 13.4.46\null }), so $\overline S\subseteq\mathcal U^{\leq d}\cap Q$ when $\dim S\leq d$. This gives $Z_d(E\|_Q)\subseteq\mathcal U^{\leq d}\cap Q$.
Conversely, for $x\in\mathcal U^{\leq d}\cap Q$ the ambient stratum through $x$ has dimension $e\leq d$. If $x$ is interior, its spatial-interior component already contains $x$. If $x$ is on the boundary, the zero section of its ambient row chart meets $\operatorname{int}(Q)$ in a connected open patch of dimension $e$ having $x$ in its closure: move the active base coordinates into their open intervals. This patch lies in one spatial-interior stratum of $E\|_Q$ of dimension $e$, so $x\in Z_d(E\|_Q)$.
The ambient identity at $Q=D$ gives $Z_d(E)=\mathcal U^{\leq d}\cap D$. Comparing it with the identity at every other node proves~\lk{section*.1768}{\textup{{\textup  {(iii)}}\null }}.
\end{proof}

\begin{lemma}[Normal continuation]
\label{lem:arrgen-normal-continuation}
Let $E$, $D$ and $Q$ be as in \lk{hypothesis.14.7.7}{Hypothesis\nobreakspace 14.7.7\null }, and let $A$ be a stratum of $E\|_Q$ in the relative interior of a coordinate face fixing a nonempty subset $J\subseteq\{1,\ldots,n\}$.
There exists a unique spatial-interior stratum $S_0$ of $E\|_Q$ satisfying
\[
  A\subseteq\overline{S_0},
  \qquad
  \dim S_0=\dim A+\abs{J}.
\]
Every other spatial-interior stratum $S$ of $E\|_Q$ with $A\subseteq\overline S$ satisfies $\dim S>\dim A+\abs{J}$.
\end{lemma}
\begin{proof}[prf:arrgen-normal-continuation]
Let $x_0\in A$.
Choose a local corner-product chart identifying an open neighbourhood $W\subseteq Q$ of $x_0$ with $\Cone(L)\times V_{\mathrm{tan}}\times[0,\varepsilon)_{\mathrm{st}}^J$ (\lk{section*.1767}{Lemma\nobreakspace 14.7.9\null \nobreakspace\textup{{\textup  {(ii)}}\null }}), so that $A\cap W$ corresponds to $\{0\}\times V_{\mathrm{tan}}\times\{0\}^J$.
Identifying $A\cap W$ with $\{0\}\times V_{\mathrm{tan}}\subseteq\Cone(L)\times V_{\mathrm{tan}}$, the product $(A\cap W)\times(0,\varepsilon)^J$ is connected and lies in a single spatial-interior stratum $S_0$ of dimension $\dim A+\abs{J}$.
Every other local spatial-interior stratum containing $x_0$ in its closure has the form $B_{\mathrm{tan}}\times(0,\varepsilon)^J$ with $A\cap W\subseteq\overline{B_{\mathrm{tan}}}\setminus B_{\mathrm{tan}}$, hence has dimension strictly greater than $\dim A+\abs{J}$.
The frontier property (\lk{section*.1297}{Proposition\nobreakspace 11.2.31\null \nobreakspace\textup{{\textup  {(ii)}}\null }}) globalizes uniqueness and the dimension bound.
\end{proof}

\begin{definition}[Normal continuation]
\label{def:arrgen-normal-continuation}
In the setting of \lk{lemma.14.7.10}{Lemma\nobreakspace 14.7.10\null }, the \emph{normal continuation} $\operatorname{cont}_{E\|_Q}(A)$ of $A$ is the unique spatial-interior stratum $S_0$ of $E\|_Q$ satisfying $A\subseteq\overline{S_0}$ and $\dim S_0=\dim A+\abs{J}$.
\end{definition}

\begin{definition}[Intrinsic normal cones]
\label{def:arrgen-intrinsic-normal-cones}
Let $E$, $D$ and $Q$ be as in \lk{hypothesis.14.7.7}{Hypothesis\nobreakspace 14.7.7\null }, with normal continuation $\operatorname{cont}_{E\|_Q}$ (\lk{definition.14.7.11}{Definition\nobreakspace 14.7.11\null }).
\begin{enumerate}[label=\textup{(\arabic*)}]
  \item\ilb{item:arrgen-complete-cuts-angular-boundaries-restricted-families}
    The \emph{angular boundary} $\partial^{\mathrm{ang}}(E\|_Q)$ is the partition of $\partial Q$ whose strata are the connected components of $\bigcup_{\operatorname{cont}_{E\|_Q}(A)=S}A$, as $S$ ranges over the spatial-interior strata of $E\|_Q$.
  \item\ilb{item:arrgen-complete-cuts-intrinsic-normal-cones-vertex-free-families}
    The restriction $E\|_Q$ is an \emph{intrinsic normal cone} if it has a unique spatial-interior $0$-stratum $\{o\}$ and admits a face-preserving stratified PL isomorphism $\overline\Cone_Q(\partial^{\mathrm{ang}}(E\|_Q))\xrightarrow{\cong}E\|_Q$ (\lk{construction.14.7.1}{Construction\nobreakspace 14.7.1\null }).
    It is \emph{vertex-free} if it has no spatial-interior $0$-stratum.
\end{enumerate}
\end{definition}

\begin{definition}[Moving arrays with conical initial source]
\label{def:arrgen-moving-cone-locus}
For $n\geq1$ and $k\geq0$, write
\[
  \Mov^{\mathrm{cone}}_{n,k}\subseteq\Mov^{\geq0}_{n,k}(1^n)
\]
for the simplicial subset of moving arrays whose initial-source vertex fibres (\lk{section*.1671}{Definition\nobreakspace 14.4.2\null \nobreakspace\textup{{\textup  {(2)}}\null }}) are intrinsic normal cones on their moving root rectangles (\lk{definition.14.7.12}{Definition\nobreakspace 14.7.12\null }).
\end{definition}

\needspace{5\baselineskip}
\begin{notation}[Boxes around an interior point]
\label{not:arrgen-sweeping-boxes}
Let $n\geq1$ and $o\in\mathring D^n$.
For every $\rho\in(0,1]$ and every $1\leq i\leq n$, set
\[
  I_i^o(\rho)=\bigl[o_i-\rho(1+o_i),\;o_i+\rho(1-o_i)\bigr].
\]
For widths $a=(a_1,\ldots,a_n)$ satisfying $1\geq a_1>\cdots>a_n>0$, every $1\leq i\leq n$, and every $\rho\in[a_i,1]$, set
\[
  B_i^{o,a}(\rho)=\prod_{j<i}[-1,1]\times I_i^o(\rho)\times\prod_{j>i}I_j^o(a_j).
\]
For every $x\in B_i^{o,a}(\rho)$, let $J_i^{o,a}(\rho;x)$ be the set of indices $j\in\{1,\ldots,n\}$ such that $x_j$ is an endpoint of the $j$th factor of $B_i^{o,a}(\rho)$.
For $k\geq0$ and $t\in(0,1]$, set $K_t=\{T\in\Delta^k:T_1<t\}$ and $\overline K_t=\{T\in\Delta^k:T_1\leq t\}$ when $k\geq1$, and set $K_t=\overline K_t=\Delta^0$ when $k=0$.
\end{notation}

\begin{hypothesis}[Pointed coordinate-flag row germ]
\label{hyp:arrgen-pointed-germ}
Let $n\geq1$, $k\geq0$, and $o\in\mathring D^n$, and let $\mathcal U$ be a coordinate-flag row germ on an open neighbourhood $\Omega\subseteq\R^n\times\DSt{k}$ of $D^n\times\DSt{k}$ (\lk{definition.13.4.5}{Definition\nobreakspace 13.4.5\null }).
Set $F=\mathcal U\|_{D^n\times\DSt{k}}$ (\lk{notation.14.3.4}{Notation\nobreakspace 14.3.4\null }, on a neighbourhood $(-1-\eta,1+\eta)^n\times\DSt{k}\subseteq\Omega$), and for $0\leq d\leq n$ let $(e_0^*\mathcal U)^{\leq d}$ be the union of the strata of $e_0^*\mathcal U$ of dimension at most~$d$.
Assume:
\begin{enumerate}[label=\textup{(\arabic*)}]
  \item\ilb{item:arrgen-pointed-germ-boundary-bound}
    for every $(x,T)\in\partial D^n\times\DSt{k}$ with active face set $J=\{j\in\{1,\ldots,n\}:\abs{x_j}=1\}$, the stratum of $\mathcal U$ through $(x,T)$ has relative spatial dimension $d\geq n-\min J+1$;
  \item\ilb{item:arrgen-pointed-germ-connected-skeleta}
    writing $Z_d=Z_d(e_0^*F)$ (\lk{notation.14.7.4}{Notation\nobreakspace 14.7.4\null }) for the closed skeleta of $e_0^*F$, which belongs to $\PLStrat$ by~\lk{section*.1773}{\textup{{\textup  {(1)}}\null }} and \lk{lemma.13.5.10}{Lemma\nobreakspace 13.5.10\null }, we have $Z_0=\{o\}$, and $Z_d$ is connected for every $0\leq d\leq n$.
\end{enumerate}
\end{hypothesis}

\begin{lemma}[Shrinking transverse boxes]
\label{lem:arrgen-shrinking-boxes}
Assume \lk{hypothesis.14.7.15}{Hypothesis\nobreakspace 14.7.15\null }, with the boxes $B_i^{o,a}(\rho)$, active face sets $J_i^{o,a}(\rho;x)$, and sets $K_\delta,\overline K_\delta$ of \lk{notation.14.7.14}{Notation\nobreakspace 14.7.14\null }.
For every open neighbourhood $\mathcal N\subseteq\Omega$ of $(o,0)$ in $\R^n\times\DSt{k}$, there exist widths $a=(a_1,\ldots,a_n)$ with $1>a_1>a_2>\cdots>a_n>0$ and a threshold $\delta\in(0,1]$ such that, setting $B_*=B_1^{o,a}(a_1)=\prod_{i=1}^n I_i^o(a_i)$:
\begin{enumerate}[label=\textup{(\roman*)}]
  \item\ilb{item:arrgen-shrinking-boxes-inside}
    $B_*\times K_\delta\subseteq\mathcal N$;
  \item\ilb{item:arrgen-shrinking-boxes-bound}
    for every $1\leq i\leq n$, every $\rho\in[a_i,1]$, every $x\in B_i^{o,a}(\rho)$ with $J=J_i^{o,a}(\rho;x)\neq\varnothing$, and every $T\in\overline K_\delta$, the stratum of $\mathcal U$ through $(x,T)$ has relative spatial dimension $d\geq n-\min J+1$, and hence $J\subseteq\{n-d+1,\ldots,n\}$.
\end{enumerate}
\end{lemma}
\begin{proof}[prf:arrgen-shrinking-boxes]
\emph{Step~1: for every $0\leq d\leq n$, $Z_d=(e_0^*\mathcal U)^{\leq d}\cap D^n$ and $Z_d\cap\{x\in D^n:\last_d x=\last_d o\}=\{o\}$.}
Fix $0\leq d\leq n$ and $x\in D^n$.
Let $\widetilde A$ be the stratum of $e_0^*\mathcal U$ through $x$, let $e=\dim\widetilde A$, and put $J=\{j\in\{1,\ldots,n\}:\abs{x_j}=1\}$.
By \lk{section*.1773}{Hypothesis\nobreakspace 14.7.15\null \nobreakspace\textup{{\textup  {(1)}}\null }}, we have $e\geq n-\min J+1$ whenever $J\neq\varnothing$, so $J\subseteq\{n-e+1,\ldots,n\}$.
By \lk{definition.13.4.5}{Definition\nobreakspace 13.4.5\null }, $e_0^*\mathcal U$ admits a row chart $\varphi\colon V\times\Cone(L)\xrightarrow{\cong}(e_0^*\mathcal U)|_W$ at $x$ with $\last_e\circ\varphi=\pr_V$ and $\varphi(V\times\{0\})=\widetilde A\cap W$.
When $e=0$, we have $J=\varnothing$ and $V=\{0\}$, so $x\in\widetilde A\cap\mathring D^n$ forms a $0$-dimensional spatial-interior stratum $S=\{x\}$ of $e_0^*F$.
When $e\geq1$, continuity of $\varphi(-,0)$ at $\last_e x$ yields an open box $V_0\subseteq V$ around $\last_e x$ such that $\varphi(V_0\times\{0\})\subseteq\{y\in\R^n:\abs{y_j}<1\text{ for every }j\notin J\}$.
Because $J\subseteq\{n-e+1,\ldots,n\}$, the intersection $V_0\cap(-1,1)^e$ is a nonempty product of open intervals, hence is connected and contains $\last_e x$ in its closure.
Therefore $\varphi((V_0\cap(-1,1)^e)\times\{0\})$ lies in a single spatial-interior stratum $S$ of $e_0^*F$ contained in $\widetilde A\cap\mathring D^n$ with $\dim S=e$, and $x\in\overline S$.
In particular, if $e\leq d$, then $x\in Z_d$, proving $(e_0^*\mathcal U)^{\leq d}\cap D^n\subseteq Z_d$.

Conversely, suppose there exists a spatial-interior stratum $S$ of $e_0^*F$ with $\dim S\leq d$ and $x\in\overline S$.
Let $\widetilde A'$ be the stratum of $e_0^*\mathcal U$ containing $S$, so $\dim\widetilde A'=\dim S\leq d$.
Since $x\in\overline S\subseteq\overline{\widetilde A'}$, the frontier property (\lk{section*.1297}{Proposition\nobreakspace 11.2.31\null \nobreakspace\textup{{\textup  {(ii)}}\null }}) gives $\widetilde A\subseteq\overline{\widetilde A'}$ and $e\leq\dim\widetilde A'\leq d$.
Hence $Z_d\subseteq(e_0^*\mathcal U)^{\leq d}\cap D^n$, and therefore $Z_d=(e_0^*\mathcal U)^{\leq d}\cap D^n$.
By \lk{definition.13.4.5}{Definition\nobreakspace 13.4.5\null } and \lk{section*.1297}{Proposition\nobreakspace 11.2.31\null \nobreakspace\textup{{\textup  {(ii)}}\null }}, $Z_d$ is a compact subpolyhedron of $D^n$.
Applying \lk{lemma.13.4.17}{Lemma\nobreakspace 13.4.17\null } to $e_0^*\mathcal U$ at $o\in\mathring D^n$ using \lk{hypothesis.14.7.15}{Hypothesis\nobreakspace 14.7.15\null }\lk{section*.1773}{\textup{{\textup  {(1)}}\null }}--\lk{section*.1774}{\textup{{\textup  {(2)}}\null }} yields $Z_d\cap\{x\in D^n:\last_d x=\last_d o\}=\{o\}$.

\emph{Step~2: the widths and~\lk{section*.1775}{\textup{{\textup  {(i)}}\null }}.}
Choose $\eta\in(0,1)$ with $\{\norm{x-o}_\infty<\eta\}\times K_\eta\subseteq\mathcal N$.
Apply \lk{lemma.13.4.18}{Lemma\nobreakspace 13.4.18\null } to $\mathcal U$ with $Q=D^n$, $b_0=0$, and centre $o$. Use the slopes $1+o_i$ and $1-o_i$ of $I_i^o$ and take $J=\{1,\ldots,n\}$. Indeed, Step~1 identifies the initial skeleta in $D^n$ with $Z_d$ and gives $Z_{n-i}\cap\{x_{>i}=o_{>i}\}=\{o\}$.
Choose the resulting widths with $a_1<\eta/2$. Then $B_*\subseteq\{\norm{x-o}_\infty<\eta\}$, because every interval $I_i^o(a_i)$ has endpoints at distance less than $2a_i$ from $o_i$. Choose $0<\delta\leq\eta$ with $\overline K_\delta\subseteq V$, where $V$ is the neighbourhood obtained from the lemma. This gives~\lk{section*.1775}{\textup{{\textup  {(i)}}\null }}.

\emph{Step~3: \lk{section*.1776}{\textup{{\textup  {(ii)}}\null }}.}
Fix $1\leq i\leq n$, $\rho\in[a_i,1]$, $x\in B_i^{o,a}(\rho)$ with $J=J_i^{o,a}(\rho;x)\neq\varnothing$, and $T\in\overline K_\delta$.
Let $d$ be the relative spatial dimension of the stratum of $\mathcal U$ through $(x,T)$, and let $j\in J$.
If $j<i$, then $\abs{x_j}=1$, so \lk{section*.1773}{Hypothesis\nobreakspace 14.7.15\null \nobreakspace\textup{{\textup  {(1)}}\null }} gives $d\geq n-j+1$.
If $j\geq i$, then $x_j\notin\operatorname{int}I_j^o(a_j)$, since it is an endpoint of $I_j^o(a_j)$ for $j>i$ and of $I_i^o(\rho)\supseteq I_i^o(a_i)$ for $j=i$. For every $\ell>j$ we have $x_\ell\in I_\ell^o(a_\ell)$. The exterior-strip avoidance of \lk{lemma.13.4.18}{Lemma\nobreakspace 13.4.18\null } therefore gives $d\geq n-j+1$.
Therefore $d\geq n-\min J+1$, which implies $J\subseteq\{n-d+1,\ldots,n\}$ and proves~\lk{section*.1776}{\textup{{\textup  {(ii)}}\null }}.
\end{proof}

\begin{proposition}[Compression onto a small box]
\label{prop:arrgen-box-compression}
Assume \lk{hypothesis.14.7.15}{Hypothesis\nobreakspace 14.7.15\null }.
Let $a=(a_1,\ldots,a_n)$, $\delta\in(0,1]$, and $B_*=B_1^{o,a}(a_1)$ satisfy \lk{lemma.14.7.16}{Lemma\nobreakspace 14.7.16\null }, and let $1=\lambda_0>\lambda_1>\cdots>\lambda_k>0$ satisfy $\lambda_1<\delta$ when $k\geq1$.
Write $e_\lambda\colon\DSt{k}\to\DSt{k}$ for the affine flag rescaling (\lk{definition.13.5.16}{Definition\nobreakspace 13.5.16\null }), with $e_\lambda=\id_{\Delta^0}$ when $k=0$.
Then both $F\|_{D^n\times e_\lambda(\DSt{k})}$ and $F\|_{B_*\times e_\lambda(\DSt{k})}$ (\lk{notation.14.3.4}{Notation\nobreakspace 14.3.4\null }) belong to $\PLStrat$, and there exists a face-preserving stratified PL isomorphism
\[
  \mathcal J_{\mathrm{box}}\colon F\|_{D^n\times e_\lambda(\DSt{k})}\xrightarrow{\;\cong\;}F\|_{B_*\times e_\lambda(\DSt{k})}
  \qquad\text{over }e_\lambda(\DSt{k}).
\]
\end{proposition}
\begin{proof}[prf:arrgen-box-compression]
Put $\Omega_\lambda=(\id_{\R^n}\times e_\lambda)^{-1}(\Omega)\subseteq\R^n\times\DSt{k}$ and $\mathcal U_\lambda=(\id_{\R^n}\times e_\lambda)^*\mathcal U$.
Because $e_\lambda$ is an affine row-preserving PL embedding (\lk{definition.13.5.16}{Definition\nobreakspace 13.5.16\null }), $\mathcal U_\lambda$ is a triangulated partition refining the rows whose row charts pull back via \lk{lemma.11.2.45}{Lemma\nobreakspace 11.2.45\null } and whose rank sets are preimages of the closed rank sets of $\mathcal U$ (\lk{lemma.13.4.13}{Lemma\nobreakspace 13.4.13\null }, \lk{section*.1406}{Definition\nobreakspace 13.4.11\null \nobreakspace\textup{{\textup  {(3)}}\null }}).
Hence $\mathcal U_\lambda$ is a naive coordinate-flag row germ on $\Omega_\lambda$ (\lk{definition.13.4.11}{Definition\nobreakspace 13.4.11\null }) and therefore a coordinate-flag row germ in $\PLStrat$ (\lk{theorem.13.4.40}{Theorem\nobreakspace 13.4.40\null }).
Applying \lk{lemma.13.5.10}{Lemma\nobreakspace 13.5.10\null } to the identity map on $\Omega_\lambda$ (\lk{definition.13.5.5}{Definition\nobreakspace 13.5.5\null }) on the closed rectangles $D^n$ and $B_*$ using \lk{section*.1773}{Hypothesis\nobreakspace 14.7.15\null \nobreakspace\textup{{\textup  {(1)}}\null }} and \lk{section*.1776}{Lemma\nobreakspace 14.7.16\null \nobreakspace\textup{{\textup  {(ii)}}\null }}, and transporting along the affine PL homeomorphism $\id_{\R^n}\times e_\lambda$ (\lk{section*.1383}{Lemma\nobreakspace 13.3.3\null \nobreakspace\textup{{\textup  {(iii)}}\null }}), places both $F\|_{D^n\times e_\lambda(\DSt{k})}$ and $F\|_{B_*\times e_\lambda(\DSt{k})}$ in $\PLStrat$.

Fix $1\leq i\leq n$ and form the compact polyhedron
\[
  \mathcal D_i=\bigl\{(x,T,\rho)\in D^n\times e_\lambda(\Delta^k)\times[a_i,1]:x\in B_i^{o,a}(\rho)\bigr\}
\]
over $[a_i,1]_\rho$, with observable $(x,T,\rho)\mapsto T$ and labels given by the finitely many traces of the strata of $\mathcal U$ meeting $D^n\times e_\lambda(\Delta^k)$ (\lk{section*.1297}{Proposition\nobreakspace 11.2.31\null \nobreakspace\textup{{\textup  {(ii)}}\null }}) together with the $2n$ signed faces of $B_i^{o,a}(\rho)$.
Fix $(x_0,T_0,\rho_0)\in\mathcal D_i$.
We construct a local product of $\mathcal D_i\to[a_i,1]$ at $(x_0,T_0,\rho_0)$ preserving $T$ and all labels (\lk{definition.12.1.1}{Definition\nobreakspace 12.1.1\null }) in two cases:
\begin{enumerate}[label=\textup{(\alph*)}]
  \item Suppose $x_{0,i}\in\operatorname{int}I_i^o(\rho_0)$.
    Then $B_i^{o,a}(\rho)$ is locally constant in $\rho$ near $(x_0,\rho_0)$, so $\id$ gives the required local product.
  \item Suppose $x_{0,i}\in\partial I_i^o(\rho_0)$.
    For every $\epsilon\in\{-,+\}$ and every $\rho\in[a_i,1]$, set $c_\epsilon(\rho)=o_i+\epsilon\rho(1-\epsilon o_i)$, and choose $\epsilon\in\{-,+\}$ with $x_{0,i}=c_\epsilon(\rho_0)$.
    Then $i\in J=J_i^{o,a}(\rho_0;x_0)$ and $T_0\in\overline K_\delta$, because $T_{0,1}\leq\lambda_1<\delta$ when $k\geq1$.
    By \lk{section*.1776}{Lemma\nobreakspace 14.7.16\null \nobreakspace\textup{{\textup  {(ii)}}\null }}, the stratum of $\mathcal U$ through $(x_0,T_0)$ has relative spatial dimension $d$ satisfying $J\subseteq\{n-d+1,\ldots,n\}$.
    By \lk{theorem.13.4.39}{Theorem\nobreakspace 13.4.39\null } applied to $\mathcal U$ at $(x_0,T_0)$, there exist an open neighbourhood $W\subseteq\Omega$ of $(x_0,T_0)$, a relatively open neighbourhood $V\subseteq\R^d$ of $\last_d x_0$, an object $F'\in\PLStrat$, a PL map $\sigma'\colon F'\to\DSt{k}$, and a stratified PL isomorphism $H'\colon F'\times V\xrightarrow{\cong}\mathcal U|_W$ satisfying $\last_d x\circ H'=\pr_V$ and $T\circ H'=\sigma'\circ\pr_{F'}$.
    Index the coordinates of $V\subseteq\R^d$ by $n-d+1,\ldots,n$, with unit vectors $e_j$.
    Put $f_0=\pr_{F'}((H')^{-1}(x_0,T_0))$.
    Every active box face of $B_i^{o,a}(\rho_0)$ at $x_0$ is a coordinate hyperplane of $V\subseteq\R^d$, every leading coordinate $j\leq n-d$ satisfies $j<i$ and therefore has $\rho$-independent box factor $[-1,1]$, and membership $T=\sigma'(f)\in e_\lambda(\Delta^k)$ depends only on $f\in F'$.
    Because $c_+(\rho_0)-c_-(\rho_0)=2\rho_0\geq2a_i>0$, we can shrink $F'$ to an open neighbourhood $F'_0$ of $f_0$ and $V$ to an open box $V_0$ around $\last_d x_0$ such that all inactive defining inequalities of $B_i^{o,a}(\rho_0)$ hold strictly on $H'(F'_0\times V_0)$ and the closure of the $i$th factor of $V_0$ does not contain $c_{-\epsilon}(\rho_0)$.
    By continuity of $c_\pm$, choose an open sub-box $V_1$ around $\last_d x_0$ with $\overline{V_1}\subseteq V_0$ and a relatively open interval $J_\rho\subseteq[a_i,1]$ around $\rho_0$ such that, for every $v\in V_1$ and every $\rho\in J_\rho$, the shifted point $v+(c_\epsilon(\rho)-c_\epsilon(\rho_0))e_i$ lies in $V_0$ and $c_{-\epsilon}(\rho)$ lies outside the $i$th factor of $V_0$.
    The preimage of $\mathcal D_i$ under the PL map $(f,v,\rho)\mapsto(H'(f,v+(c_\epsilon(\rho)-c_\epsilon(\rho_0))e_i),\rho)$ on $F'_0\times V_1\times J_\rho$ is $C\times J_\rho$, where $C\subseteq F'_0\times V_1$ is cut out by $\sigma'(f)\in e_\lambda(\Delta^k)$ and the active inequalities of $B_i^{o,a}(\rho_0)$.
    Restricting the map to $C\times J_\rho$ produces the required local product preserving $T$ and all labels.
\end{enumerate}
Applying \lk{proposition.12.1.10}{Proposition\nobreakspace 12.1.10\null } yields a PL homeomorphism $G_i\colon B_i^{o,a}(1)\times e_\lambda(\Delta^k)\xrightarrow{\cong}B_i^{o,a}(a_i)\times e_\lambda(\Delta^k)$ over $e_\lambda(\Delta^k)$ preserving all $2n$ signed box faces and every stratum of $\mathcal U$, hence preserving rowwise connected components on every open face.

Since $B_n^{o,a}(1)=D^n$, $B_1^{o,a}(a_1)=B_*$, and for every $2\leq j\leq n$ we have $B_j^{o,a}(a_j)=B_{j-1}^{o,a}(1)$, the composite $\mathcal J_{\mathrm{box}}=G_1\circ\cdots\circ G_n$ is the required face-preserving stratified PL isomorphism.
\end{proof}

\begin{lemma}[Normal continuation is invariant under face isomorphisms]
\label{lem:arrgen-continuation-invariance}
Let $n\geq1$, and let $Q$ and $Q'$ be nodes of transverse binary slicing trees for $E,E'\in\Norm_{n,0,0}$.
Every face-preserving stratified PL isomorphism $f\colon E\|_Q\xrightarrow{\cong}E'\|_{Q'}$ satisfies $f\circ\operatorname{cont}_{E\|_Q}=\operatorname{cont}_{E'\|_{Q'}}\circ f$ (\lk{definition.14.7.11}{Definition\nobreakspace 14.7.11\null }) and carries $\partial^{\mathrm{ang}}(E\|_Q)$ onto $\partial^{\mathrm{ang}}(E'\|_{Q'})$ and intrinsic normal cones onto intrinsic normal cones (\lk{definition.14.7.12}{Definition\nobreakspace 14.7.12\null }).
\end{lemma}
\begin{proof}[prf:arrgen-continuation-invariance]
The isomorphism $f$ preserves frontier order, dimensions, and face labels.
By the characterization of \lk{lemma.14.7.10}{Lemma\nobreakspace 14.7.10\null }, $f\circ\operatorname{cont}_{E\|_Q}=\operatorname{cont}_{E'\|_{Q'}}\circ f$.
Hence $f$ carries $\partial^{\mathrm{ang}}(E\|_Q)$ onto $\partial^{\mathrm{ang}}(E'\|_{Q'})$ (\lk{section*.1771}{Definition\nobreakspace 14.7.12\null \nobreakspace\textup{{\textup  {(1)}}\null }}).

In ordered affine coordinates, the cone $Cb$ on the boundary map $b=f|_{\partial Q}$ is therefore a face-preserving stratified PL isomorphism $\overline\Cone_Q(\partial^{\mathrm{ang}}(E\|_Q))\xrightarrow{\cong}\overline\Cone_{Q'}(\partial^{\mathrm{ang}}(E'\|_{Q'}))$ (\lk{proposition.A.11.3}{Proposition\nobreakspace A.11.3\null }, \lk{construction.14.7.1}{Construction\nobreakspace 14.7.1\null }).
If $h\colon\overline\Cone_Q(\partial^{\mathrm{ang}}(E\|_Q))\xrightarrow{\cong}E\|_Q$ and $\{o\}$ exhibit $E\|_Q$ as an intrinsic normal cone, then $f\circ h\circ(Cb)^{-1}$ and $\{f(o)\}$ exhibit $E'\|_{Q'}$ as one (\lk{section*.1772}{Definition\nobreakspace 14.7.12\null \nobreakspace\textup{{\textup  {(2)}}\null }}).
The converse is the same statement for $f^{-1}$.
\end{proof}

\needspace{10\baselineskip}
\begin{theorem}[Recognizing atoms by incidence]
\label{thm:arrgen-atom-incidence}
Let $E$, $D$ and $Q$ be as in \lk{hypothesis.14.7.7}{Hypothesis\nobreakspace 14.7.7\null }.
Under the ordered affine identification $Q\cong D^n$ (\lk{convention.14.3.3}{Convention\nobreakspace 14.3.3\null }), put $F=E\|_Q$ (\lk{notation.14.3.4}{Notation\nobreakspace 14.3.4\null }) and $Z_d=Z_d(F)$ ($0\leq d\leq n$, \lk{notation.14.7.4}{Notation\nobreakspace 14.7.4\null }).
\begin{enumerate}[label=\textup{(\roman*)}]
  \item\ilb{item:arrgen-atom-incidence-equiv}
    The following three conditions are equivalent:
    \begin{enumerate}[label=\textup{(\alph*)}]
      \item\ilb{item:arrgen-atom-incidence-cone}
        $F$ is an intrinsic normal cone (\lk{definition.14.7.12}{Definition\nobreakspace 14.7.12\null });
      \item\ilb{item:arrgen-atom-incidence-vertex}
        there exists a spatial-interior $0$-stratum $\{o\}$ of $F$ such that, for every spatial-interior stratum $S$ of $F$, $o\in\overline S$;
      \item\ilb{item:arrgen-atom-incidence-skeleta}
        there exists $o\in\mathring D^n$ with $Z_0=\{o\}$, and for every $0\leq d\leq n$ the closed skeleton $Z_d$ is connected.
    \end{enumerate}
  \item\ilb{item:arrgen-atom-incidence-iso}
    When the equivalent conditions of~\lk{section*.1780}{\textup{{\textup  {(i)}}\null }} hold, there exists a face-preserving stratified PL isomorphism
    \[
      \Psi_{\mathrm{cone}}\colon F\xrightarrow{\;\cong\;}\overline\Cone_{D^n}\bigl(\partial^{\mathrm{ang}}(F)\bigr)
    \]
    (\lk{construction.14.7.1}{Construction\nobreakspace 14.7.1\null }) restricting to $\id_{\partial D^n}$ on $\partial D^n$.
  \item\ilb{item:arrgen-atom-incidence-normal-atoms}
    When $Q=D$, so that $F\in\Norm_{n,0,0}$ on $D^n$, we have $\partial^{\mathrm{ang}}(F)=\Ang(\partial F)$ on $\partial D^n$ (\lk{section*.1619}{Construction\nobreakspace 13.12.1\null \nobreakspace\textup{{\textup  {(3)}}\null }}), and the equivalent conditions of~\lk{section*.1780}{\textup{{\textup  {(i)}}\null }} are also equivalent to each of the following:
    \begin{enumerate}[label=\textup{(\alph*)}]
      \item\ilb{item:arrgen-intrinsic-continuation-radial}
        there exists a signed-face-preserving stratified PL isomorphism $\overline\Cone_{D^n}(\Ang(\partial F))\xrightarrow{\cong}F$;
      \item\ilb{item:arrgen-intrinsic-continuation-atom}
        $\operatorname{int}(F)\in\Past(\FlagR{n})$ is a geometric $n$-atom (\lk{definition.14.7.2}{Definition\nobreakspace 14.7.2\null }).
    \end{enumerate}
\end{enumerate}
\end{theorem}
\begin{proof}[prf:arrgen-atom-incidence]
\emph{Step~1: implications~\lk{section*.1781}{\textup{{\textup  {(i)}}\null }\nobreakspace \textup{{\textup  {(a)}}\null }}~$\Rightarrow$~\lk{section*.1782}{\textup{{\textup  {(i)}}\null }\nobreakspace \textup{{\textup  {(b)}}\null }}~$\Rightarrow$~\lk{section*.1783}{\textup{{\textup  {(i)}}\null }\nobreakspace \textup{{\textup  {(c)}}\null }}.}
In $\overline\Cone_{D^n}(\partial^{\mathrm{ang}}(F))$ (\lk{construction.14.7.1}{Construction\nobreakspace 14.7.1\null }), the apex $\{0\}$ is a spatial-interior $0$-stratum lying in the closure of every spatial-interior stratum.
Transporting along a face-preserving stratified PL isomorphism $\overline\Cone_{D^n}(\partial^{\mathrm{ang}}(F))\xrightarrow{\cong}F$ shows that~\lk{section*.1781}{\textup{{\textup  {(i)}}\null }\nobreakspace \textup{{\textup  {(a)}}\null }} implies~\lk{section*.1782}{\textup{{\textup  {(i)}}\null }\nobreakspace \textup{{\textup  {(b)}}\null }}.
Assume~\lk{section*.1782}{\textup{{\textup  {(i)}}\null }\nobreakspace \textup{{\textup  {(b)}}\null }}, and let $\{o\}$ be a spatial-interior $0$-stratum of $F$ such that, for every spatial-interior stratum $S$ of $F$, $o\in\overline S$.
Every spatial-interior $0$-stratum $\{o'\}$ of $F$ is closed in $D^n$, so $o\in\overline{\{o'\}}=\{o'\}$ yields $o'=o$ and hence $Z_0=\{o\}$.
For every $0\leq d\leq n$, $Z_d$ is a union of connected closed sets $\overline S$ each containing $o$, so $Z_d$ is connected.
This establishes~\lk{section*.1783}{\textup{{\textup  {(i)}}\null }\nobreakspace \textup{{\textup  {(c)}}\null }}.

\emph{Step~2: compression onto a transverse box $B_*$ inside a vertex star.}
Assume~\lk{section*.1783}{\textup{{\textup  {(i)}}\null }\nobreakspace \textup{{\textup  {(c)}}\null }}, and let $o\in\mathring D^n$ satisfy $Z_0=\{o\}$.
Let $\mathcal U$ be the unmarked continuation $E^{\mathrm{unm}}$ (\lk{construction.14.3.7}{Construction\nobreakspace 14.3.7\null }) transported along the ordered affine identification $Q\xrightarrow{\cong}D^n$ (\lk{convention.14.3.3}{Convention\nobreakspace 14.3.3\null }) to an open neighbourhood $\Omega\subseteq\R^n$ of $D^n$.
Then $\mathcal U$ is a coordinate-flag row germ on $\Omega$ with $\mathcal U\|_{D^n}=F$ (\lk{section*.1766}{Lemma\nobreakspace 14.7.9\null \nobreakspace\textup{{\textup  {(i)}}\null }}, \lk{proposition.13.5.3}{Proposition\nobreakspace 13.5.3\null }, \lk{lemma.13.5.4}{Lemma\nobreakspace 13.5.4\null }).
It satisfies \lk{section*.1773}{Hypothesis\nobreakspace 14.7.15\null \nobreakspace\textup{{\textup  {(1)}}\null }} by \lk{section*.1767}{Lemma\nobreakspace 14.7.9\null \nobreakspace\textup{{\textup  {(ii)}}\null }} and \lk{section*.1774}{Hypothesis\nobreakspace 14.7.15\null \nobreakspace\textup{{\textup  {(2)}}\null }} by~\lk{section*.1783}{\textup{{\textup  {(i)}}\null }\nobreakspace \textup{{\textup  {(c)}}\null }}.
Choose a compatible finite geometric triangulation of $F$ on $D^n$ having $o$ as a vertex (\lk{proposition.A.11.8}{Proposition\nobreakspace A.11.8\null }), and let $\mathcal N\subseteq\mathring D^n$ be the open star of $o$ in this triangulation.
Applying \lk{lemma.14.7.16}{Lemma\nobreakspace 14.7.16\null } and \lk{proposition.14.7.17}{Proposition\nobreakspace 14.7.17\null } at $k=0$ yields widths $1>a_1>\cdots>a_n>0$, the box $B_*=B_1^{o,a}(a_1)\subseteq\mathcal N$ (\lk{notation.14.7.14}{Notation\nobreakspace 14.7.14\null }), and a face-preserving stratified PL isomorphism $\mathcal J_{\mathrm{box}}\colon F\xrightarrow{\cong}F\|_{B_*}$.

We verify that $B_*$ is a transverse node for $E$ (\lk{definition.14.7.5}{Definition\nobreakspace 14.7.5\null }).
For every $1\leq j\leq n$, write $I_j^o(a_j)=[c_{j,-},c_{j,+}]$.
Cut $D^n=B_n^{o,a}(1)$ successively for $j=n,n-1,\ldots,1$: start from $B_j^{o,a}(1)$, cut in coordinate $j$ at $c_{j,-}$, cut the upper piece at $c_{j,+}$, and keep the middle piece $B_j^{o,a}(a_j)$, which equals $B_{j-1}^{o,a}(1)$ for $j\geq2$ and $B_*$ for $j=1$.
Fix $1\leq j\leq n$.
Because $a_j<1$ and $o\in\mathring D^n$, both $c_{j,-}$ and $c_{j,+}$ lie in $(-1,1)$.
Let $Q'\subseteq B_j^{o,a}(1)$ be a node being cut in coordinate $j$, and let $x\in Q'\cap\{x_j=c_{j,\pm}\}$.
Then $x\in B_j^{o,a}(a_j)$ and $j\in J_j^{o,a}(a_j;x)$, so \lk{section*.1776}{Lemma\nobreakspace 14.7.16\null \nobreakspace\textup{{\textup  {(ii)}}\null }} at $\rho=a_j$ shows that the stratum of $\mathcal U$ through $x$ has dimension $d\geq n-\min J_j^{o,a}(a_j;x)+1\geq n-j+1$.
On the other hand, every spatial-interior stratum $A$ of $F\|_{Q'}$ is open in a stratum $S$ of $\mathcal U$ with $\dim A=\dim S$, and every point of $\overline A\subseteq\overline S$ lies in a stratum of $\mathcal U$ of dimension at most $\dim S$ (\lk{section*.1297}{Proposition\nobreakspace 11.2.31\null \nobreakspace\textup{{\textup  {(ii)}}\null }}).
Hence $Z_{n-j}(F\|_{Q'})$ is contained in the union of the strata of $\mathcal U$ of dimension at most $n-j$ and does not contain $x$.
Thus $(Q'\cap\{x_j=c_{j,\pm}\})\cap Z_{n-j}(F\|_{Q'})=\varnothing$.
Therefore every one of the $2n$ separators is transverse, and $B_*$ is a transverse node for $E$.

\emph{Step~3: radial comparison and boundary cancellation.}
Since $B_*\subseteq\mathcal N$, for every $y\in\partial B_*$ the open simplex of the triangulation containing $y$ has $o$ as a vertex and therefore contains the open segment $(o,y)=\{(1-t)o+ty:t\in(0,1)\}$.
Hence, for every $y\in\partial B_*$, the point $y$ and the segment $(o,y)$ lie in one stratum of $\mathcal U$.
Let $S\neq\{o\}$ be a spatial-interior stratum of $F\|_{B_*}$.
Under the polar homeomorphism $(0,1)\times\partial B_*\xrightarrow{\cong}\operatorname{int}(B_*)\setminus\{o\}$, $(t,y)\mapsto(1-t)o+ty$, we have
\[
  S=\bigl\{(1-t)o+ty:t\in(0,1),\ y\in U_S\bigr\},
  \qquad
  U_S=\bigl\{y\in\partial B_*:(o,y)\subseteq S\bigr\},
\]
and $U_S$ is connected.
Let $J\subseteq\{1,\ldots,n\}$ be nonempty, let $A$ be a boundary stratum of $F\|_{B_*}$ in the relative interior of a coordinate face fixing exactly the coordinates in $J$, and suppose $y\in A\cap U_S$.
The corner-product chart of \lk{section*.1767}{Lemma\nobreakspace 14.7.9\null \nobreakspace\textup{{\textup  {(ii)}}\null }} yields $\dim S=\dim A+\abs{J}$ and $y\in\overline{(o,y)}\subseteq\overline S$.
By \lk{lemma.14.7.10}{Lemma\nobreakspace 14.7.10\null }, we obtain $\operatorname{cont}_{F\|_{B_*}}(A)=S$.
Hence $U_S=\bigcup_{\operatorname{cont}_{F\|_{B_*}}(A')=S}A'$, so the connected sets $U_S$ are the strata of $\partial^{\mathrm{ang}}(F\|_{B_*})$ (\lk{section*.1771}{Definition\nobreakspace 14.7.12\null \nobreakspace\textup{{\textup  {(1)}}\null }}).

We verify that the boundary partition of $\overline\Cone_{D^n}(\partial^{\mathrm{ang}}(F))$ on $\partial D^n$ (\lk{construction.14.7.1}{Construction\nobreakspace 14.7.1\null }) equals $F|_{\partial D^n}$.
Let $\sigma$ be a signed open face of $\partial D^n$ fixing a nonempty coordinate set $J'\subseteq\{1,\ldots,n\}$, and let $U\in\partial^{\mathrm{ang}}(F)$, which is a connected component of $\bigcup_{\operatorname{cont}_F(A')=S'}A'$ for a spatial-interior stratum $S'$ of $F$.
Every boundary stratum $A'$ of $F$ contained in $U\cap\sigma$ satisfies $\dim A'=\dim S'-\abs{J'}$ (\lk{lemma.14.7.10}{Lemma\nobreakspace 14.7.10\null }).
Because $F\in\PLStrat$, the frontier dimension inequality (\lk{section*.1297}{Proposition\nobreakspace 11.2.31\null \nobreakspace\textup{{\textup  {(ii)}}\null }}) shows that no such boundary stratum lies in the closure of another; hence distinct boundary strata in $U\cap\sigma$ are mutually separated in $U\cap\sigma$, and they are the connected components of $U\cap\sigma$.

Set $b=\mathcal J_{\mathrm{box}}|_{\partial D^n}\colon\partial D^n\xrightarrow{\cong}\partial B_*$.
By \lk{lemma.14.7.18}{Lemma\nobreakspace 14.7.18\null }, $b$ carries $F|_{\partial D^n}$ onto $(F\|_{B_*})|_{\partial B_*}$ and $\partial^{\mathrm{ang}}(F)$ onto $\partial^{\mathrm{ang}}(F\|_{B_*})$.
Define the linear cone extension $Cb\colon D^n\xrightarrow{\cong}B_*$ by
\[
  (Cb)(tz)=(1-t)o+t\,b(z)
  \qquad\bigl(z\in\partial D^n,\ t\in[0,1]\bigr).
\]
Then $Cb$ is a face-preserving stratified PL isomorphism $\overline\Cone_{D^n}(\partial^{\mathrm{ang}}(F))\xrightarrow{\cong}F\|_{B_*}$ (\lk{proposition.A.11.3}{Proposition\nobreakspace A.11.3\null }).
Therefore $\Psi_{\mathrm{cone}}=(Cb)^{-1}\circ\mathcal J_{\mathrm{box}}\colon F\xrightarrow{\cong}\overline\Cone_{D^n}(\partial^{\mathrm{ang}}(F))$ is a face-preserving stratified PL isomorphism restricting to $\id_{\partial D^n}$ on $\partial D^n$, establishing~\lk{section*.1784}{\textup{{\textup  {(ii)}}\null }}.
Since $Z_0=\{o\}$, the stratum $\{o\}$ is the unique spatial-interior $0$-stratum of $F$, so $\Psi_{\mathrm{cone}}^{-1}$ establishes~\lk{section*.1781}{\textup{{\textup  {(i)}}\null }\nobreakspace \textup{{\textup  {(a)}}\null }} (\lk{section*.1772}{Definition\nobreakspace 14.7.12\null \nobreakspace\textup{{\textup  {(2)}}\null }}) and completes~\lk{section*.1780}{\textup{{\textup  {(i)}}\null }}.

\emph{Step~4: angular boundary, radial cones, and geometric atoms when $Q=D$.}
Assume $Q=D$, so $F\in\Norm_{n,0,0}$ on $D^n$.
Use the angular collar products of \lk{section*.1621}{Lemma\nobreakspace 13.12.2\null \nobreakspace\textup{{\textup  {(ii)}}\null }} for $\partial F$, with a common collar width $\delta$ of $F$ and its profiles.
In each chart, the marked pieces over a stratum $S$ of the interior profile continue into the interior stratum containing $S\times(0,\delta)^J$, of dimension $\dim S+\abs{J}$, by \lk{lemma.14.7.10}{Lemma\nobreakspace 14.7.10\null }.
Distinct profile strata continuing into the same interior stratum have equal dimension, so they are mutually separated (\lk{section*.1297}{Proposition\nobreakspace 11.2.31\null \nobreakspace\textup{{\textup  {(ii)}}\null }}).
Thus the restrictions of $\partial^{\mathrm{ang}}(F)$ and $\Ang(\partial F)$ have the same local components $S\times\partial([0,\delta)^J)$, which are locally connected and relatively open in their global pieces by separation and finiteness of the profiles.
By \lk{lemma.13.3.5}{Lemma\nobreakspace 13.3.5\null }, we obtain $\partial^{\mathrm{ang}}(F)=\Ang(\partial F)$.

If~\lk{section*.1781}{\textup{{\textup  {(i)}}\null }\nobreakspace \textup{{\textup  {(a)}}\null }} holds, then $\partial^{\mathrm{ang}}(F)=\Ang(\partial F)$ gives~\lk{section*.1786}{\textup{{\textup  {(iii)}}\null }\nobreakspace \textup{{\textup  {(a)}}\null }}.
Conversely, suppose $h\colon\overline\Cone_{D^n}(\Ang(\partial F))\xrightarrow{\cong}F$ is a signed-face-preserving stratified PL isomorphism as in~\lk{section*.1786}{\textup{{\textup  {(iii)}}\null }\nobreakspace \textup{{\textup  {(a)}}\null }}.
By \lk{construction.14.7.1}{Construction\nobreakspace 14.7.1\null }, the strata of $\overline\Cone_{D^n}(\Ang(\partial F))$ in $\mathring D^n$ are $\{0\}$ and the sets $\{x\in\mathring D^n\setminus\{0\}:x/\norm{x}_\infty\in U\}$ for $U\in\Ang(\partial F)$, each homeomorphic to $U\times(0,1)$ and therefore of dimension $\dim U+1\geq1$ (\lk{section*.1620}{Lemma\nobreakspace 13.12.2\null \nobreakspace\textup{{\textup  {(i)}}\null }}, \lk{section*.1296}{Proposition\nobreakspace 11.2.31\null \nobreakspace\textup{{\textup  {(i)}}\null }}).
Because $h$ preserves every signed face and stratum dimensions, $\{h(0)\}$ is the unique spatial-interior $0$-stratum of $F$; together with $\partial^{\mathrm{ang}}(F)=\Ang(\partial F)$, this gives~\lk{section*.1781}{\textup{{\textup  {(i)}}\null }\nobreakspace \textup{{\textup  {(a)}}\null }}.

Finally, write $Y=\operatorname{int}(F)\in\Past(\FlagR{n})$ (\lk{theorem.13.8.11}{Theorem\nobreakspace 13.8.11\null }).
The compression homeomorphism $\varrho^n\colon\R^n\xrightarrow{\cong}\mathring D^n$ (\lk{notation.13.6.7}{Notation\nobreakspace 13.6.7\null }, \lk{lemma.13.8.3}{Lemma\nobreakspace 13.8.3\null }) carries the strata of $Y$ bijectively onto the spatial-interior strata of $F$ and carries singletons, which are the $0$-dimensional strata (\lk{section*.1296}{Proposition\nobreakspace 11.2.31\null \nobreakspace\textup{{\textup  {(i)}}\null }}), bijectively onto the spatial-interior $0$-strata of $F$.
Because $\mathring D^n$ is open in $D^n$, for every $o_Y\in\R^n$ and every stratum $S$ of $Y$, with $o=\varrho^n(o_Y)$ and $S'=\varrho^n(S)$, we have $o_Y\in\overline S$ in $\R^n$ if and only if $o\in\overline{S'}$ in $\mathring D^n$, which holds if and only if $o\in\overline{S'}$ in $D^n$.
If $\{o\}$ is a spatial-interior $0$-stratum of $F$ such that $o\in\overline{S'}$ for every spatial-interior stratum $S'$ of $F$, then for every spatial-interior $0$-stratum $\{o'\}$ of $F$ we have $o\in\overline{\{o'\}}=\{o'\}$, so $o'=o$.
Hence~\lk{section*.1787}{\textup{{\textup  {(iii)}}\null }\nobreakspace \textup{{\textup  {(b)}}\null }} is equivalent to~\lk{section*.1782}{\textup{{\textup  {(i)}}\null }\nobreakspace \textup{{\textup  {(b)}}\null }}, proving~\lk{section*.1785}{\textup{{\textup  {(iii)}}\null }}.
\end{proof}

\needspace{10\baselineskip}
\begin{corollary}[Characterizations of atomic families]
\label{cor:arrgen-intrinsic-atom-equiv}
Let $p\geq0$, let $n\geq0$, and let $E\in\Past(\FlagR{n}\times\Delta^p)$ (\lk{definition.13.6.2}{Definition\nobreakspace 13.6.2\null }).
For $n=0$, $E$ is the one-piece partition $\{\Delta^p\}$, which is a family of geometric $0$-atoms, and its unique stratum is the graph of the constant PL map $\Delta^p\to\R^0$.
For $n\geq1$, the following four conditions are equivalent:
\begin{enumerate}[label=\textup{(\roman*)}]
  \item\ilb{item:arrgen-intrinsic-atom-equiv-fibres}
    $E$ is a family of geometric $n$-atoms over $\Delta^p$ (\lk{definition.14.7.2}{Definition\nobreakspace 14.7.2\null });
  \item\ilb{item:arrgen-intrinsic-atom-equiv-one-fibre}
    there exist $q_0\in\Delta^p$ and a $0$-dimensional stratum $\{o_0\}$ of $E_{q_0}$ such that, for every stratum $S$ of $E_{q_0}$, $o_0$ lies in the closure $\overline S$ of $S$ in $\R^n$;
  \item\ilb{item:arrgen-intrinsic-atom-equiv-section}
    $E$ has a stratum $O\subseteq\R^n\times\Delta^p$ of relative spatial dimension~$0$ (\lk{definition.13.2.13}{Definition\nobreakspace 13.2.13\null }) such that, for every stratum $S$ of $E$, $O$ is contained in the closure $\overline S$ of $S$ in $\R^n\times\Delta^p$;
  \item\ilb{item:arrgen-intrinsic-atom-equiv-cone}
    for every $q\in\Delta^p$, the normal model $\widehat{E_q}\in\Norm_{n,0,0}$ (\lk{theorem.13.8.11}{Theorem\nobreakspace 13.8.11\null }) admits a signed-face-preserving stratified PL isomorphism $\overline\Cone_{D^n}(\Ang(\partial\widehat{E_q}))\xrightarrow{\cong}\widehat{E_q}$ (\lk{construction.14.7.1}{Construction\nobreakspace 14.7.1\null }).
\end{enumerate}
Moreover, when these equivalent conditions hold for $n\geq1$, the stratum $O$ of~\lk{section*.1791}{\textup{{\textup  {(iii)}}\null }} is the unique stratum of $E$ of relative spatial dimension~$0$ and is the graph of a PL section $o\colon\Delta^p\to\R^n$.
\end{corollary}
\begin{proof}[prf:arrgen-intrinsic-atom-equiv]
When $n=0$, the only pasting family on $\R^0\times\Delta^p$ is the row partition $E=\{\Delta^p\}$ (\lk{definition.13.6.2}{Definition\nobreakspace 13.6.2\null }).
Its stratum has relative spatial dimension~$0$ and is the graph of the constant PL map $\Delta^p\to\R^0$, and every fibre $E_q=\{\{0\}\}$ is a geometric $0$-atom (\lk{definition.14.7.2}{Definition\nobreakspace 14.7.2\null }).
Assume now that $n\geq1$.
Let $F=\widehat E\in\Norm_{n,0}(\Delta^p)$ be the normal model of $E$ (\lk{theorem.13.8.11}{Theorem\nobreakspace 13.8.11\null }), so $E$ corresponds to $F^\circ$ under the homeomorphism $\varrho^n\times\id_{\Delta^p}\colon\R^n\times\Delta^p\xrightarrow{\cong}\mathring D^n\times\Delta^p$ (\lk{notation.13.6.7}{Notation\nobreakspace 13.6.7\null }, \lk{lemma.13.8.3}{Lemma\nobreakspace 13.8.3\null }).
For every $q_0\in\Delta^p$, \lk{section*.1556}{Proposition\nobreakspace 13.10.1\null \nobreakspace\textup{{\textup  {(i)}}\null }} provides a face-preserving stratified PL isomorphism $G_{q_0}\colon F_{q_0}\times\Delta^p\xrightarrow{\cong}F$ over $\Delta^p$.
Conjugating $G_{q_0}|_{\mathring D^n\times\Delta^p}$ by $\varrho^n\times\id_{\Delta^p}$ yields a homeomorphism $\widetilde G_{q_0}\colon\R^n\times\Delta^p\xrightarrow{\cong}\R^n\times\Delta^p$ over $\Delta^p$ that carries the strata $S_0\times\Delta^p$ of $E_{q_0}\times\Delta^p$ bijectively onto the strata of $E$, preserves relative spatial dimensions and closures, and identifies every fibre $E_q$ stratum-preservingly and homeomorphically with $E_{q_0}$.

\emph{Implication~\lk{section*.1789}{\textup{{\textup  {(i)}}\null }}~$\Rightarrow$~\lk{section*.1790}{\textup{{\textup  {(ii)}}\null }}.}
Choose a point $q_0\in\Delta^p$ and evaluate~\lk{section*.1789}{\textup{{\textup  {(i)}}\null }} at $q_0$.

\emph{Implications~\lk{section*.1790}{\textup{{\textup  {(ii)}}\null }}~$\Rightarrow$~\lk{section*.1789}{\textup{{\textup  {(i)}}\null }}, \lk{section*.1791}{\textup{{\textup  {(iii)}}\null }}, and the section property.}
Assume~\lk{section*.1790}{\textup{{\textup  {(ii)}}\null }} at $q_0\in\Delta^p$ with $0$-dimensional stratum $\{o_0\}$ of $E_{q_0}$.
For every $0$-dimensional stratum $\{o'\}$ of $E_{q_0}$, the singleton $\{o'\}$ is closed in $\R^n$, so $o_0\in\overline{\{o'\}}=\{o'\}$ implies $o'=o_0$.
Thus $\{o_0\}$ is the unique $0$-dimensional stratum of $E_{q_0}$, so $E_{q_0}$ is a geometric $n$-atom.
For every $q\in\Delta^p$, because $\widetilde G_{q_0}$ identifies $E_q$ homeomorphically with $E_{q_0}$ preserving strata and hence singletons, which are the $0$-dimensional strata (\lk{section*.1296}{Proposition\nobreakspace 11.2.31\null \nobreakspace\textup{{\textup  {(i)}}\null }}), the fibre $E_q$ is a geometric $n$-atom.
This proves~\lk{section*.1789}{\textup{{\textup  {(i)}}\null }}.

Set $O=\widetilde G_{q_0}(\{o_0\}\times\Delta^p)$, which is a stratum of $E$ of relative spatial dimension~$0$.
For every stratum $S=\widetilde G_{q_0}(S_0\times\Delta^p)$ of $E$, we have $o_0\in\overline{S_0}$ and hence $\{o_0\}\times\Delta^p\subseteq\overline{S_0\times\Delta^p}$, so $O\subseteq\overline S$.
Every stratum $O'$ of $E$ of relative spatial dimension~$0$ has the form $\widetilde G_{q_0}(S'_0\times\Delta^p)$ for a $0$-dimensional stratum $S'_0$ of $E_{q_0}$, which is a singleton $\{o'\}$ (\lk{section*.1296}{Proposition\nobreakspace 11.2.31\null \nobreakspace\textup{{\textup  {(i)}}\null }}); hence $o'=o_0$ and $O'=O$.
Therefore $O=E^{\leq0}$, which is a closed subpolyhedron of $\R^n\times\Delta^p$ (\lk{corollary.13.4.44}{Corollary\nobreakspace 13.4.44\null }, \lk{lemma.13.4.46}{Lemma\nobreakspace 13.4.46\null }).
Let $R>0$ be an end radius of $E$ (\lk{definition.13.6.2}{Definition\nobreakspace 13.6.2\null }).
By \lk{section*.1514}{Lemma\nobreakspace 13.6.10\null \nobreakspace\textup{{\textup  {(i)}}\null }}, we have $O\subseteq[-R,R]^n\times\Delta^p$, so $O$ is a compact subpolyhedron of $[-R,R]^n\times\Delta^p$ (\lk{proposition.A.11.1}{Proposition\nobreakspace A.11.1\null }).
The PL projection $\pr_{\Delta^p}|_O\colon O\to\Delta^p$ is bijective, since for every $q\in\Delta^p$ its fibre over $q$ is $\{\widetilde G_{q_0}(o_0,q)\}$.
Since $O$ is compact, it is a PL isomorphism (\lk{section*.1248}{Lemma\nobreakspace 11.1.17\null \nobreakspace\textup{{\textup  {(ii)}}\null }}).
Its inverse $q\mapsto(o(q),q)$ defines a PL section $o\colon\Delta^p\to\R^n$ with graph $O$.
This proves~\lk{section*.1791}{\textup{{\textup  {(iii)}}\null }} and the uniqueness and PL-section assertions.

\emph{Implication~\lk{section*.1791}{\textup{{\textup  {(iii)}}\null }}~$\Rightarrow$~\lk{section*.1790}{\textup{{\textup  {(ii)}}\null }}.}
Assume~\lk{section*.1791}{\textup{{\textup  {(iii)}}\null }} with relative-dimension-$0$ stratum $O$ of $E$.
Choose $q_0\in\Delta^p$ and write $\widetilde G_{q_0}^{-1}(O)=S_*\times\Delta^p$ for a $0$-dimensional stratum $S_*$ of $E_{q_0}$.
By \lk{section*.1296}{Proposition\nobreakspace 11.2.31\null \nobreakspace\textup{{\textup  {(i)}}\null }}, $S_*$ is a singleton $\{o_0\}$.
For every stratum $S_0$ of $E_{q_0}$, applying $\widetilde G_{q_0}^{-1}$ to $O\subseteq\overline{\widetilde G_{q_0}(S_0\times\Delta^p)}$ yields $\{o_0\}\times\Delta^p\subseteq\overline{S_0\times\Delta^p}=\overline{S_0}\times\Delta^p$, and hence $o_0\in\overline{S_0}$.

\emph{Equivalence~\lk{section*.1789}{\textup{{\textup  {(i)}}\null }}~$\Leftrightarrow$~\lk{section*.1792}{\textup{{\textup  {(iv)}}\null }}.}
For every $q\in\Delta^p$, applying \lk{section*.1785}{Theorem\nobreakspace 14.7.19\null \nobreakspace\textup{{\textup  {(iii)}}\null }} to $\widehat{E_q}\in\Norm_{n,0,0}$ shows that $E_q=\operatorname{int}(\widehat{E_q})$ is a geometric $n$-atom if and only if $\widehat{E_q}$ admits a signed-face-preserving stratified PL isomorphism $\overline\Cone_{D^n}(\Ang(\partial\widehat{E_q}))\xrightarrow{\cong}\widehat{E_q}$.
Quantifying over $q\in\Delta^p$ yields~\lk{section*.1789}{\textup{{\textup  {(i)}}\null }}~$\Leftrightarrow$~\lk{section*.1792}{\textup{{\textup  {(iv)}}\null }}.
\end{proof}

\begin{proposition}[Atomic families form components]
\label{prop:arrgen-atom-components}
Let $n\geq1$ and $k\geq0$.
\begin{enumerate}[label=\textup{(\roman*)}]
  \item\ilb{item:arrgen-atom-components-normal}
    The simplicial subset $\Cone^{\mathrm{nor}}_n\subseteq\Norm_{n,0}$ (\lk{definition.14.7.3}{Definition\nobreakspace 14.7.3\null }) consists of the simplices whose vertex fibres are intrinsic normal cones on $D^n$ and is a union of connected components.
    Its preimage $(\Norm_{n,k})_{\mathrm{atom}}=(e_0^*)^{-1}(\Cone^{\mathrm{nor}}_n)\subseteq\Norm_{n,k}$ is a union of connected components, and for every $p\geq0$, a family $E\in\Past(\FlagR{n}\times\DSt{k}\times\Delta^p)$ is atomic if and only if $\widehat E\in(\Norm_{n,k})_{\mathrm{atom}}$.
  \item\ilb{item:arrgen-atom-components-arrays}
    The simplicial subset $\Mov^{\mathrm{cone}}_{n,k}\subseteq\Mov^{\geq0}_{n,k}(1^n)$ (\lk{definition.14.7.13}{Definition\nobreakspace 14.7.13\null }) is a union of connected components, and under \lk{section*.1722}{Theorem\nobreakspace 14.5.11\null \nobreakspace\textup{{\textup  {(i)}}\null }} the space of atomic families $(\PastR{n}_k)_{\mathrm{atom}}\subseteq\PastR{n}_k$ corresponds to the union of path components
    \[
      \varphi_k\bigl(\abs{(\Norm_{n,k})_{\mathrm{atom}}}\bigr)=\psi_n\abs{\Mov^{\mathrm{cone}}_{n,k}}\subseteq\ArrayR{n}_k(1^n).
    \]
\end{enumerate}
\end{proposition}
\begin{proof}[prf:arrgen-atom-components]
\emph{Assertion~\lk{section*.1794}{\textup{{\textup  {(i)}}\null }}.}
By \lk{section*.1785}{Theorem\nobreakspace 14.7.19\null \nobreakspace\textup{{\textup  {(iii)}}\null }}, applied to the tree with no cuts, a family $A\in\Norm_{n,0,0}$ is an intrinsic normal cone on $D^n$ if and only if $\operatorname{int}(A)$ is a geometric $n$-atom, that is, if and only if $A$ is the normal model of a geometric $n$-atom (\lk{theorem.13.8.11}{Theorem\nobreakspace 13.8.11\null }).
Let $p\geq0$, let $F\in\Norm_{n,0,p}$, and let $q_0\in\Delta^p$ be a vertex.
By \lk{section*.1556}{Proposition\nobreakspace 13.10.1\null \nobreakspace\textup{{\textup  {(i)}}\null }}, there is a face-preserving stratified PL isomorphism $F_{q_0}\times\Delta^p\xrightarrow{\cong}F$ over $\Delta^p$, so by \lk{lemma.14.7.18}{Lemma\nobreakspace 14.7.18\null } every fibre of $F$ is an intrinsic normal cone if and only if $F_{q_0}$ is.
Hence the condition defining $\Cone^{\mathrm{nor}}_n$, which concerns only vertices, is constant along every edge of $\Norm_{n,0}$, and $\Cone^{\mathrm{nor}}_n\subseteq\Norm_{n,0}$ is a union of connected components.
So is its preimage $(\Norm_{n,k})_{\mathrm{atom}}$ under the simplicial map $e_0^*$.

Let $E\in\Past(\FlagR{n}\times\DSt{k}\times\Delta^p)$ and $q\in\Delta^p$, and let $g_q$ be the inclusion of the point $(e_0,q)$ into $\DSt{k}\times\Delta^p$.
Then $g_q^*\widehat E$ is normal with interior $g_q^*E$ (\lk{section*.1553}{Theorem\nobreakspace 13.9.1\null \nobreakspace\textup{{\textup  {(iv)}}\null }}, \lk{section*.1547}{Proposition\nobreakspace 13.8.18\null \nobreakspace\textup{{\textup  {(i)}}\null }}), so it is the normal model of $(e_0^*E)_q$ (\lk{theorem.13.8.11}{Theorem\nobreakspace 13.8.11\null }).
Hence $E$ is atomic if and only if every fibre of $e_0^*\widehat E$ is an intrinsic normal cone, and by the preceding paragraph it suffices to test the vertices, which is the condition $\widehat E\in(\Norm_{n,k})_{\mathrm{atom}}$.

\emph{Assertion~\lk{section*.1795}{\textup{{\textup  {(ii)}}\null }}.}
Let $(a,E)\in\Mov^{\geq0}_{n,k}(1^n)_p$, choose a chart tuple $\phi$ over $\Delta^p$ with $\phi^*E\in\Grid^{\geq0}_{n,k}(1^n)_p$ (\lk{section*.1671}{Definition\nobreakspace 14.4.2\null \nobreakspace\textup{{\textup  {(2)}}\null }}), and let $H\in\Norm_{n,k,p}$ correspond to $\phi^*E$ under \lk{lemma.14.3.13}{Lemma\nobreakspace 14.3.13\null }.
Let $v\in\Delta^p$ be a vertex.
By chart independence at $v$ (\lk{section*.1673}{Lemma\nobreakspace 14.4.3\null \nobreakspace\textup{{\textup  {(ii)}}\null }}), we may test $E_v$ in the ordered affine chart of $D_a(v)$, so $(e_0^*E)_v$ is a normal family on $D_a(v)$ (\lk{section*.1553}{Theorem\nobreakspace 13.9.1\null \nobreakspace\textup{{\textup  {(iv)}}\null }}).
The increasing PL homeomorphisms $\phi_{i,v}$ define a face-preserving stratified PL isomorphism $(e_0^*H)_v\xrightarrow{\cong}(e_0^*E)_v$ (\lk{section*.1381}{Lemma\nobreakspace 13.3.3\null \nobreakspace\textup{{\textup  {(i)}}\null }}).
By \lk{lemma.14.7.18}{Lemma\nobreakspace 14.7.18\null }, one of these fibres is an intrinsic normal cone if and only if the other is.
By~\lk{section*.1794}{\textup{{\textup  {(i)}}\null }}, the condition on $(e_0^*H)_v$ does not depend on the vertex $v$.
Hence $\Mov^{\mathrm{cone}}_{n,k}$ is a union of connected components.

The standard chart recovers $H$ from $\sigma_*H$ (\lk{notation.14.4.15}{Notation\nobreakspace 14.4.15\null }), so the same comparison gives $\sigma_*^{-1}(\Mov^{\mathrm{cone}}_{n,k})=(\Norm_{n,k})_{\mathrm{atom}}$.
Since $\sigma_*$ is a weak equivalence (\lk{section*.1696}{Proposition\nobreakspace 14.4.16\null \nobreakspace\textup{{\textup  {(ii)}}\null }}) and $\varphi_k=\psi_n\circ\abs{\sigma_*}$ (\lk{construction.14.4.21}{Construction\nobreakspace 14.4.21\null }, \lk{notation.14.5.6}{Notation\nobreakspace 14.5.6\null }), we obtain $\varphi_k(\abs{(\Norm_{n,k})_{\mathrm{atom}}})=\psi_n\abs{\Mov^{\mathrm{cone}}_{n,k}}$ as unions of path components.
By~\lk{section*.1794}{\textup{{\textup  {(i)}}\null }} and \lk{corollary.13.9.4}{Corollary\nobreakspace 13.9.4\null }, the interior map identifies $\abs{(\Norm_{n,k})_{\mathrm{atom}}}$ with $(\PastR{n}_k)_{\mathrm{atom}}$, which is the required correspondence under \lk{section*.1722}{Theorem\nobreakspace 14.5.11\null \nobreakspace\textup{{\textup  {(i)}}\null }}.
\end{proof}

\section{Strong partitions and normalization}\label{sec:arrgen-normalization}

Complete transverse slicing partitions form open, filtered posets (\lk{lemma.14.8.5}{Lemma\nobreakspace 14.8.5\null }, \lk{proposition.14.8.6}{Proposition\nobreakspace 14.8.6\null }).
Orthant-trace overlays of strong partitions form strong carrier systems with normal regions (\lk{lemma.14.8.17}{Lemma\nobreakspace 14.8.17\null }).
Directed preparation (\lk{lemma.14.8.29}{Lemma\nobreakspace 14.8.29\null }) and slab compression (\lk{proposition.14.8.30}{Proposition\nobreakspace 14.8.30\null }) then prove \lk{theorem.14.8.33}{Theorem\nobreakspace 14.8.33\null }: for an admissible predicate on slicing partitions (\lk{hypothesis.14.8.32}{Hypothesis\nobreakspace 14.8.32\null }), the strong ones resolve normal families.
The Free Generation Theorem applies it to all complete transverse slicing partitions, with empty avoidance locus $Z_{\mathrm{forb}}$.
The cluster arrays of \lk{chapter.17}{Chapter\nobreakspace 17\null } apply it with a compact locus $Z_{\mathrm{forb}}$ disjoint from the separators.

\begin{definition}[Complete slicing partitions]
\label{def:arrgen-complete-cuts}
Let $E\in\Norm_{n,0,0}$ on a full-dimensional closed rectangle $D\subset\R^n$.
A transverse slicing partition $P$ of $D$ for $E$ (\lk{definition.14.7.5}{Definition\nobreakspace 14.7.5\null }) is \emph{complete} for $E$ if, for every leaf $L\in P$, the face-refined restriction $E\|_L$ (\lk{notation.14.3.4}{Notation\nobreakspace 14.3.4\null }) is vertex-free or an intrinsic normal cone (\lk{definition.14.7.12}{Definition\nobreakspace 14.7.12\null }).
Write $\Cut^{\mathrm{tr}}(E)$ for the poset of complete transverse slicing partitions of $D$ for $E$, ordered by refinement $\preceq$ (\lk{section*.1732}{Definition\nobreakspace 14.6.2\null \nobreakspace\textup{{\textup  {(2)}}\null }}).
\end{definition}

\begin{lemma}[Vertex-free restrictions remain vertex-free]
\label{lem:arrgen-vertex-free-restriction}
Let $E$, $D$, $Q$ and $T$ be as in \lk{hypothesis.14.7.7}{Hypothesis\nobreakspace 14.7.7\null }, and let $Q'\subseteq Q$ be a node of $T$.
If $E\|_Q$ is vertex-free (\lk{definition.14.7.12}{Definition\nobreakspace 14.7.12\null }), then $E\|_{Q'}$ is vertex-free.
\end{lemma}
\begin{proof}[prf:arrgen-vertex-free-restriction]
By \lk{lemma.14.7.6}{Lemma\nobreakspace 14.7.6\null }, $Z_0(E\|_{Q'})\subseteq Z_0(E\|_Q)=\varnothing$, so $E\|_{Q'}$ has no spatial-interior $0$-stratum.
\end{proof}

\begin{lemma}[Cutting a normal cone]
\label{lem:arrgen-cone-caps}
Let $E$, $D$ and $Q$ be as in \lk{hypothesis.14.7.7}{Hypothesis\nobreakspace 14.7.7\null }, and let $(Q,i,c)$ be a transverse separator for $E$ (\lk{definition.14.7.5}{Definition\nobreakspace 14.7.5\null }).
Suppose $E\|_Q$ is an intrinsic normal cone with unique spatial-interior $0$-stratum $\{o\}$ (\lk{definition.14.7.12}{Definition\nobreakspace 14.7.12\null }).
Then $o_i\neq c$.
Write $Q_o\ni o$ for the child of $Q$ across $x_i=c$ containing $o$, and write $Q_{\mathrm{cap}}$ (the \emph{cap}) for the other child.
Then there exists a face-preserving stratified PL isomorphism $E\|_Q\xrightarrow{\cong}E\|_{Q_o}$, and every spatial-interior stratum $S$ of $E\|_{Q_{\mathrm{cap}}}$ satisfies $\dim S\geq n-i+1$.
\end{lemma}
\begin{proof}[prf:arrgen-cone-caps]
Transversality excludes $o\in Z_0(E\|_Q)\subseteq Z_{n-i}(E\|_Q)$ from $\{x_i=c\}$, so $o_i\neq c$.
Put $d=n-i$ and $t=\operatorname{sgn}(c-o_i)\,(x_i-c)$ on $Q$, so that $t(o)<0$ and $Q_{\mathrm{cap}}=\{x\in Q:t\geq0\}$.
Every spatial-interior stratum $S$ of $E\|_Q$ is connected and satisfies $o\in\overline S$ (\lk{theorem.14.7.19}{Theorem\nobreakspace 14.7.19\null }).
If $S$ met $\{t>0\}$ with $\dim S\leq d$, then connectedness of $t(S)$ would force $S$ to meet $\{t=0\}$, contradicting transversality.
Every spatial-interior stratum of $E\|_{Q_{\mathrm{cap}}}$ is an open subset of such a stratum $S$, hence has dimension at least $n-i+1$.

By compactness of $Z_d(E\|_Q)$, choose $\varepsilon>0$ with $t(o)<-\varepsilon$ such that $Z_d(E\|_Q)\cap\{x\in Q:t\geq-\varepsilon\}=\varnothing$, and put $t_1=\max_Q t$.
Let $F_{\mathrm{strip}}$ be the partition of $\{x\in Q:-\varepsilon\leq t\leq t_1\}$ into the connected components of the intersections of the strata of $E^{\mathrm{unm}}$ with the signed open faces of $Q$ in the coordinates other than $i$, so that the two ends in coordinate $i$ are not marked.
Let $F_0$ be its slice at $t=-\varepsilon$.
At a point $x$ of the strip, let $e$ be the dimension of the stratum of $E^{\mathrm{unm}}$ through $x$ and let $J$ be the active boundary coordinates in $Q$.
The corner-product chart continues that stratum to the interior at the same dimension (\lk{section*.1767}{Lemma\nobreakspace 14.7.9\null \nobreakspace\textup{{\textup  {(ii)}}\null }}).
If $e\leq n-i$, its interior part would put $x$ in the closed skeleton $Z_{n-i}(E)\cap Q=Z_{n-i}(E\|_Q)$ (\lk{section*.1768}{Lemma\nobreakspace 14.7.9\null \nobreakspace\textup{{\textup  {(iii)}}\null }}).
Thus $e\geq n-i+1$. The corner-product chart also gives $J\subseteq\{n-e+1,\ldots,n\}$, so $J\cup\{i\}$ lies among the last $e$ coordinates of the ambient row chart (\lk{definition.13.2.16}{Definition\nobreakspace 13.2.16\null }).

Shrink the row-chart base to a product of coordinate intervals.
Varying its $i$th coordinate leaves the other boundary coordinates and the cone factor fixed, and hence preserves the retained strata and marked faces.
At a strip endpoint use a relative interval.
This gives local products over $t$, and compactness makes the projection proper.
Integrating via \lk{proposition.12.1.10}{Proposition\nobreakspace 12.1.10\null } yields a stratified PL isomorphism $G\colon F_0\times[-\varepsilon,t_1]\xrightarrow{\cong}F_{\mathrm{strip}}$ over $[-\varepsilon,t_1]$.
Compress $[-\varepsilon,t_1]\xrightarrow{\cong}[-\varepsilon,0]$ affinely relative to $-\varepsilon$ inside $G$, extend by $\id$ on $\{t\leq-\varepsilon\}$, and mark the end faces $\{t=t_1\}$ of $Q$ and $\{t=0\}$ of $Q_o$ again.
This produces a face-preserving stratified PL isomorphism $E\|_Q\xrightarrow{\cong}E\|_{Q_o}$.
\end{proof}

\begin{notation}[Validity domains]
\label{not:arrgen-validity-domains}
Let $K$ be a parameter polytope, let $\mathcal E\in\Norm_{n,0}(K)$ on a full-dimensional closed rectangle $D$, and let $\Cut^{\mathrm{tr}}$ be as in \lk{definition.14.8.1}{Definition\nobreakspace 14.8.1\null }.
For a binary slicing tree $T$ and a slicing partition $P$ of $D$, put
\begin{equations*}[rL]
  \operatorname{Val}_T^{\mathrm{tr}}(\mathcal E)&=\bigl\{p\in K:T\text{ is transverse for }\mathcal E_p\bigr\},\\
  \operatorname{Val}_T^{\mathrm{c}}(\mathcal E)&=\bigl\{p\in\operatorname{Val}_T^{\mathrm{tr}}(\mathcal E):\Leaf(T)\in\Cut^{\mathrm{tr}}(\mathcal E_p)\bigr\},\\
  \operatorname{Val}_P^{\mathrm{c}}(\mathcal E)&=\bigl\{p\in K:P\in\Cut^{\mathrm{tr}}(\mathcal E_p)\bigr\}.
\end{equations*}
\end{notation}

\begin{lemma}[Complete transverse slicing partitions are nonempty and filtered]
\label{lem:arrgen-complete-partitions-filtered}
Let $E\in\Norm_{n,0,0}$ on a full-dimensional closed rectangle $D\subset\R^n$, with $\Cut^{\mathrm{tr}}(E)$ as in \lk{definition.14.8.1}{Definition\nobreakspace 14.8.1\null }.
\begin{enumerate}[label=\textup{(\roman*)}]
  \item\ilb{item:arrgen-complete-partitions-filtered-nonempty}
    The poset $\Cut^{\mathrm{tr}}(E)$ is nonempty.
  \item\ilb{item:arrgen-complete-partitions-filtered-joins-tr}
    If $P_1$ and $P_2$ are transverse slicing partitions of $D$ for $E$, then $P_1\vee P_2$ is transverse for $E$.
  \item\ilb{item:arrgen-complete-partitions-filtered-joins-c}
    If $P_1,P_2\in\Cut^{\mathrm{tr}}(E)$, then $P_1\vee P_2\in\Cut^{\mathrm{tr}}(E)$; in particular, $\Cut^{\mathrm{tr}}(E)$ is filtered.
  \item\ilb{item:arrgen-complete-partitions-filtered-refinements}
    If $P\in\Cut^{\mathrm{tr}}(E)$ and $P\preceq P'$ with $P'$ transverse for $E$, then $P'\in\Cut^{\mathrm{tr}}(E)$.
\end{enumerate}
\end{lemma}
\begin{proof}[prf:arrgen-complete-partitions-filtered]
\emph{Assertion~\lk{section*.1799}{\textup{{\textup  {(i)}}\null }}.}
Since $E$ is a substratification (\lk{definition.13.8.7}{Definition\nobreakspace 13.8.7\null }, \lk{definition.13.2.11}{Definition\nobreakspace 13.2.11\null }), its strata form a locally finite family on the compact rectangle $D$ (\lk{section*.1297}{Proposition\nobreakspace 11.2.31\null \nobreakspace\textup{{\textup  {(ii)}}\null }}), so $E$ has finitely many spatial-interior $0$-strata.
If none exist, then $\{D\}\in\Cut^{\mathrm{tr}}(E)$.
Otherwise, choose a compatible finite geometric triangulation of $E$ on $D$ (\lk{proposition.A.11.8}{Proposition\nobreakspace A.11.8\null }).
For an interior $0$-stratum $\{v\}$ in a non-complete leaf $Q$ of a current transverse tree, choose an open neighbourhood $U\subseteq\operatorname{int}(Q)$ of $v$ contained in the open star of $v$ in the triangulation (and meeting no other $0$-stratum).
By \lk{section*.1768}{Lemma\nobreakspace 14.7.9\null \nobreakspace\textup{{\textup  {(iii)}}\null }}, $Z_d(E\|_Q)=(E^{\mathrm{unm}})^{\leq d}\cap Q$ for every $d$.
Apply \lk{lemma.13.4.18}{Lemma\nobreakspace 13.4.18\null } to $E^{\mathrm{unm}}$ on $Q$ with centre $v$, equal slopes $\lambda_i^-=\lambda_i^+=1$, and $J=\varnothing$, with widths $\delta_1,\ldots,\delta_n>0$ so small that $B=\prod_{i=1}^n[v_i-\delta_i,v_i+\delta_i]\subseteq U$.
Then, for every $1\leq i\leq n$,
\[
  Z_{n-i}(E\|_Q)\cap\bigl\{x\in Q:x_i=v_i\pm\delta_i,\ \abs{x_j-v_j}\leq\delta_j\text{ for }j>i\bigr\}=\varnothing.
\]
Put $Q_{n+1}=Q$ and $Q_i=\{x\in Q:\abs{x_j-v_j}\leq\delta_j\text{ for }j>i\}$.
By induction for $i=n,n-1,\ldots,1$, using \lk{section*.1768}{Lemma\nobreakspace 14.7.9\null \nobreakspace\textup{{\textup  {(iii)}}\null }} to identify $Z_{n-i}(E\|_{Q_i})=Z_{n-i}(E\|_Q)\cap Q_i$ (and likewise on $Q_i\cap\{x_i\geq v_i-\delta_i\}$), the separators $Q_i\cap\{x_i=v_i-\delta_i\}$ and $(Q_i\cap\{x_i\geq v_i-\delta_i\})\cap\{x_i=v_i+\delta_i\}$ are transverse in their parent nodes.
These $2n$ successive transverse separators cut $B=Q_0$ from $Q$.
For every spatial-interior stratum $S\neq\{v\}$ of $E\|_B$ and every $y\in S$, the open segment $(v,y)$ lies in the same open simplex of the star as $y$ and hence in $S$, so $v\in\overline S$.
By \lk{theorem.14.7.19}{Theorem\nobreakspace 14.7.19\null }, $E\|_B$ is an intrinsic normal cone.
Repeating on remaining non-complete leaves terminates after finitely many steps, because the number of interior $0$-strata inside non-complete leaves strictly decreases at each step, while all previously complete leaves remain complete by \lk{lemma.14.8.3}{Lemma\nobreakspace 14.8.3\null } and \lk{lemma.14.8.2}{Lemma\nobreakspace 14.8.2\null }.
This produces a partition in $\Cut^{\mathrm{tr}}(E)$.

\emph{Assertions~\lk{section*.1800}{\textup{{\textup  {(ii)}}\null }}--\lk{section*.1802}{\textup{{\textup  {(iv)}}\null }}.}
Let $T_1$ and $T_2$ be transverse binary slicing trees presenting $P_1$ and $P_2$.
Grafting $T_2|_L$ onto each leaf $L$ of $T_1$ presents $P_1\vee P_2$, with every separator contained in a separator of $T_1$ or $T_2$ (\lk{section*.1734}{Lemma\nobreakspace 14.6.6\null \nobreakspace\textup{{\textup  {(ii)}}\null }}).
By \lk{section*.1768}{Lemma\nobreakspace 14.7.9\null \nobreakspace\textup{{\textup  {(iii)}}\null }}, every clipped separator avoids $Z_{n-i}$ of its parent node, so $P_1\vee P_2$ is transverse for $E$, proving~\lk{section*.1800}{\textup{{\textup  {(ii)}}\null }}.
When $P_1\in\Cut^{\mathrm{tr}}(E)$, applying \lk{lemma.14.8.3}{Lemma\nobreakspace 14.8.3\null } and \lk{lemma.14.8.2}{Lemma\nobreakspace 14.8.2\null } inductively down each clipped tree $T_2|_L$ shows that every leaf of $P_1\vee P_2$ is vertex-free or an intrinsic normal cone, so $P_1\vee P_2\in\Cut^{\mathrm{tr}}(E)$.
Together with~\lk{section*.1799}{\textup{{\textup  {(i)}}\null }}, this proves~\lk{section*.1801}{\textup{{\textup  {(iii)}}\null }}.
Finally, if $P\in\Cut^{\mathrm{tr}}(E)$ and $P\preceq P'$ with $P'$ transverse for $E$, then $P'=P\vee P'\in\Cut^{\mathrm{tr}}(E)$, proving~\lk{section*.1802}{\textup{{\textup  {(iv)}}\null }}.
\end{proof}

\begin{proposition}[Complete partitions are open in parameters]
\label{prop:arrgen-open-validity-domains}
Let $K$ be a parameter polytope and let $\mathcal E\in\Norm_{n,0}(K)$ on a full-dimensional closed rectangle $D$, with validity domains as in \lk{notation.14.8.4}{Notation\nobreakspace 14.8.4\null }.
\begin{enumerate}[label=\textup{(\roman*)}]
  \item\ilb{item:arrgen-open-validity-domains-tree}
    For every binary slicing tree $T$ on $D$, the sets $\operatorname{Val}_T^{\mathrm{tr}}(\mathcal E)$ and $\operatorname{Val}_T^{\mathrm{c}}(\mathcal E)$ are open in $K$, and the intrinsic-normal-cone and vertex-free leaf types of $T$ are locally constant on $\operatorname{Val}_T^{\mathrm{tr}}(\mathcal E)$.
  \item\ilb{item:arrgen-open-validity-domains-partition}
    For every slicing partition $P$ of $D$, the set
    \[
      \operatorname{Val}_P^{\mathrm{c}}(\mathcal E)=\bigcup_{\Leaf(T)=P}\operatorname{Val}_T^{\mathrm{c}}(\mathcal E)
    \]
    is open in $K$, and for every affine map $a\colon K'\to K$ of parameter polytopes,
    \[
      \operatorname{Val}_P^{\mathrm{c}}(a^*\mathcal E)=a^{-1}\bigl(\operatorname{Val}_P^{\mathrm{c}}(\mathcal E)\bigr).
    \]
\end{enumerate}
\end{proposition}
\begin{proof}[prf:arrgen-open-validity-domains]
\emph{Step~1: compactness of $Z_d^{\mathrm{rel}}(\mathcal E)$ and openness of $\operatorname{Val}_T^{\mathrm{tr}}(\mathcal E)$.}
Fix $p_*\in K$ and let $G\colon\mathcal E_{p_*}\times K\xrightarrow{\cong}\mathcal E$ be a normalized face-preserving external splitting (\lk{section*.1556}{Proposition\nobreakspace 13.10.1\null \nobreakspace\textup{{\textup  {(i)}}\null }}).
Because $G$ carries every closed face of $D$ onto itself and every interior stratum $S_*\times K$ onto a stratum $S$ with $\overline S=G(\overline{S_*}\times K)$, the closed relative-$d$ skeleton $Z_d^{\mathrm{rel}}(\mathcal E)$ (\lk{notation.14.7.4}{Notation\nobreakspace 14.7.4\null }) is compact in $D\times K$ with fibre $Z_d(\mathcal E_p)$ over every $p\in K$.
Whenever all proper ancestor separators of a node $Q$ of $T$ are transverse for $\mathcal E_p$, we have $Z_{n-i}(\mathcal E_p\|_Q)=Z_{n-i}(\mathcal E_p)\cap Q$ by \lk{section*.1768}{Lemma\nobreakspace 14.7.9\null \nobreakspace\textup{{\textup  {(iii)}}\null }}.
Hence for each internal separator $(Q,i,c)$ of $T$, the intersection $F_{Q,i,c}=((Q\cap\{x_i=c\})\times K)\cap Z_{n-i}^{\mathrm{rel}}(\mathcal E)$ is compact, and induction on tree depth yields
\[
  \operatorname{Val}_T^{\mathrm{tr}}(\mathcal E)=K\setminus\bigcup_{(Q,i,c)\in T}\pr_K(F_{Q,i,c}),
\]
which is open in $K$.

\emph{Step~2: local constancy of leaf types and openness of $\operatorname{Val}_T^{\mathrm{c}}(\mathcal E)$ and $\operatorname{Val}_P^{\mathrm{c}}(\mathcal E)$.}
For every $p_0\in\operatorname{Val}_T^{\mathrm{tr}}(\mathcal E)$, choose a compact convex polyhedral neighbourhood $W\subseteq\operatorname{Val}_T^{\mathrm{tr}}(\mathcal E)$ of $p_0$.
Let $L\in\Leaf(T)$ and $(x_0,p)\in L\times W$, and apply \lk{theorem.13.4.39}{Theorem\nobreakspace 13.4.39\null } at $(x_0,p)$ to the unmarked continuation $\mathcal E^{\mathrm{unm}}$ for one collar width, whose fibre over $p$ is $(\mathcal E_p)^{\mathrm{unm}}$ (\lk{section*.1381}{Lemma\nobreakspace 13.3.3\null \nobreakspace\textup{{\textup  {(i)}}\null }}).
By \lk{section*.1767}{Lemma\nobreakspace 14.7.9\null \nobreakspace\textup{{\textup  {(ii)}}\null }}, the active face coordinates of $L$ at $x_0$ lie among the tail coordinates of this product.
Keeping the inactive inequalities of $L$ strict, marking the active end faces in these tail coordinates, and restricting the parameter to $W$, we obtain face-preserving local parameter products of $\mathcal E\|_{L\times W}\to W$.
Since $W$ is a compact convex polytope, it admits the stationary PL contraction of \lk{lemma.12.1.5}{Lemma\nobreakspace 12.1.5\null } onto $p_0$, so \lk{theorem.12.1.12}{Theorem\nobreakspace 12.1.12\null } integrates these local products to a face-preserving stratified PL splitting $\mathcal E_{p_0}\|_L\times W\xrightarrow{\cong}\mathcal E\|_{L\times W}$ over $W$.
By \lk{lemma.14.7.18}{Lemma\nobreakspace 14.7.18\null }, the intrinsic-normal-cone and vertex-free leaf types are constant on $W$.
This makes $\operatorname{Val}_T^{\mathrm{c}}(\mathcal E)$ open in $K$, proving~\lk{section*.1804}{\textup{{\textup  {(i)}}\null }}.
Therefore $\operatorname{Val}_P^{\mathrm{c}}(\mathcal E)=\bigcup_{\Leaf(T)=P}\operatorname{Val}_T^{\mathrm{c}}(\mathcal E)$ is open in $K$, and the pullback identity holds pointwise by $(a^*\mathcal E)_{p'}=\mathcal E_{a(p')}$, proving~\lk{section*.1805}{\textup{{\textup  {(ii)}}\null }}.
\end{proof}

\begin{definition}[Orthant traces of slicing trees]
\label{def:arrgen-orthant-traces}
Let $D=\prod_{i=1}^n[a_i,b_i]\subset\R^n$ be a full-dimensional closed rectangle, let $T$ be a binary slicing tree on $D$ (\lk{section*.1731}{Definition\nobreakspace 14.6.2\null \nobreakspace\textup{{\textup  {(1)}}\null }}), let $R\subseteq D$ be a closed coordinate subrectangle fixing exactly the coordinates $x_j=\tau_j$ for $j\in J$, and let $\sigma\in\{-,+\}^J$ be an incident normal orthant pointing into $D$, meaning $\sigma_j=+$ if $\tau_j=a_j$ and $\sigma_j=-$ if $\tau_j=b_j$.
The \emph{orthant trace} of $T$ on $R$ along $\sigma$ is the binary slicing tree on $R$ (in the free coordinates $\{1,\ldots,n\}\setminus J$) obtained by following $T$ down from its root $D$ to $R$:
\begin{enumerate}[label=\textup{(\arabic*)}]
  \item at an internal node $(Q,i,c)$ with $i\in J$, follow the unique child containing $\tau_i$ if $\tau_i\neq c$, and follow the $\sigma_i$-child if $\tau_i=c$;
  \item at an internal node $(Q,i,c)$ with $i\notin J$, clip the separator $x_i=c$ to the current subrectangle if $c$ lies strictly inside its $i$th interval, and follow the unique side containing the current subrectangle otherwise.
\end{enumerate}
Write $\operatorname{Tr}_{R,\sigma}(T)$ for its leaf set, a slicing partition of $R$.
\end{definition}

For $J=\varnothing$, the orthant trace of $T$ on $R$ is the clipped slicing tree $T|_R$ of \lk{construction.14.6.3}{Construction\nobreakspace 14.6.3\null }.

\begin{definition}[Supported assembly atlases]
\label{def:arrgen-assembly-atlas}
Let $D=\prod_{i=1}^n[a_i,b_i]\subset\R^n$ be a full-dimensional closed rectangle, let $P$ be a slicing partition of $D$, and let $\cC\subseteq\Rect(P)$ be a finite subset of $P$-rectangles (\lk{definition.14.6.4}{Definition\nobreakspace 14.6.4\null }).
A \emph{supported assembly atlas} $\cA$ for $(P,\cC)$ consists of:
\begin{itemize}
  \item a finite collection $\cA$ of nonempty closed coordinate subrectangles of $D$;
  \item distinguished subsets $\operatorname{Prim}_d\subseteq\cA$ of \emph{primitive $d$-rectangles} for $0\leq d\leq n$, writing $\operatorname{Prim}_d(R)=\{Q\in\operatorname{Prim}_d:Q\subseteq R\}$ for every $R\in\cA$, such that $P_R=\operatorname{Prim}_{\dim R}(R)$ is a slicing partition of $R$ (in its free coordinates) for every $R\in\cA$;
\end{itemize}
satisfying the following four axioms:
\begin{enumerate}[label=\textup{(A\arabic*)}]
  \item\ilb{item:arrgen-assembly-atlas-top}
    $\operatorname{Prim}_n=P$;
  \item\ilb{item:arrgen-assembly-atlas-regions}
    $\cA$ contains $\cC$, all coordinate faces of members of $\cA$, and all nodes and separating facets of at least one binary slicing tree presenting $P_R$ for every $R\in\cA$;
  \item\ilb{item:arrgen-assembly-atlas-intersections}
    for every $R_1,R_2\in\cA$ with $I=R_1\cap R_2\neq\varnothing$, we have $I\in\cA$, and for every $s\in\{1,2\}$, every tree $U$ presenting $P_{R_s}$, and every orthant $\sigma$ on $I$ pointing into $R_s$,
    \[
      \operatorname{Tr}_{I,\sigma}(U)\preceq P_I,
      \qquad\text{with equality if }\dim I=\dim R_s
      \qquad(\lk{definition.14.8.7}{Definition\nobreakspace 14.8.7\null });
    \]
  \item\ilb{item:arrgen-orthant-trace-atlas-hereditary-facet-support}
    for every $R\in\cA$ and every $0\leq d<\dim R$,
    \[
      \operatorname{Prim}_d(R)=\bigcup_{Q'\in\operatorname{Prim}_{d+1}(R)}\ \bigcup_{F\text{ a facet of }Q'}P_F,
    \]
    and for every facet $F$ of a member of $\operatorname{Prim}_{d+1}(R)$ and every tree $T$ presenting $P$,
    \[
      P_F=\bigvee_\sigma\operatorname{Tr}_{F,\sigma}(T),
    \]
    where $\sigma$ ranges over all orthants on $F$ pointing into $D$.
\end{enumerate}
For $X\in\cA$, the \emph{supported subatlas} of $\cA$ on $X$ consists of the members of $\cA$ contained in $X$ with the primitive rectangles $\operatorname{Prim}_d(X)$ for $0\leq d\leq\dim X$, where the orthants in~\lk{section*.1810}{\textup{{\textup  {(A4)}}\null }} still point into $D$.
\end{definition}

\begin{construction}[Tuple-cell assembly atlas]
\label{con:arrgen-tuple-cell-atlas}
Let $D$, $P$ and $\cC$ be as in \lk{definition.14.8.8}{Definition\nobreakspace 14.8.8\null }, write $V_i=V_i(P)$ for the endpoint sets of $P$ (\lk{definition.14.6.4}{Definition\nobreakspace 14.6.4\null }), and choose a presenting binary slicing tree $T$ of $P$.
A coordinate plane $H=\{x_j=\tau_j:j\in J\}$ is \emph{listed} if $\tau_j\in V_j$ for every $j\in J$.

For every listed plane $H$, let $U_H$ be the binary slicing tree on $H\cap D$ obtained from the orthant traces of $T$ on $H\cap D$ along the orthants $\sigma\in\{-,+\}^J$ pointing into $D$ (\lk{definition.14.8.7}{Definition\nobreakspace 14.8.7\null }), taken in lexicographic order, by grafting each trace, clipped to $L$ (\lk{construction.14.6.3}{Construction\nobreakspace 14.6.3\null }), onto every leaf $L$ of the tree obtained from the preceding ones.
It presents the join of these traces (\lk{section*.1734}{Lemma\nobreakspace 14.6.6\null \nobreakspace\textup{{\textup  {(ii)}}\null }}).
Call its leaves the \emph{tuple cells} on $H$.

Set $\operatorname{Prim}_n=P$, and recursively for $d=n-1,n-2,\ldots,0$, let $\operatorname{Prim}_d$ consist of all tuple cells $Q$ on listed $d$-planes satisfying
\[
  Q\subseteq\bigcup_{Q'\in\operatorname{Prim}_{d+1}}\partial Q',
\]
where $\partial Q'$ is the boundary of $Q'$ in its affine span.
Let $\cA(P,\cC)$ be the smallest collection of closed coordinate subrectangles of $D$ that contains $\bigcup_{d=0}^n\operatorname{Prim}_d$, $\cC$, and all nodes of $T$, and is closed under coordinate faces, nonempty intersections, and, for every member $R$ spanning a listed plane $H$, all nodes and separating facets of the clipped tree $U_H|_R$.
\end{construction}

\begin{lemma}[Leaves of an orthant trace]
\label{lem:arrgen-orthant-trace-leaves}
Let $D$, $T$, $R$, $J$, $\tau$ and $\sigma$ be as in \lk{definition.14.8.7}{Definition\nobreakspace 14.8.7\null }, and let $\sigma_j=\pm$ act on $\R$ as multiplication by $\pm1$.
The nodes of the orthant trace of $T$ on $R$ along $\sigma$ are the rectangles $Q\cap R$ for the nodes $Q$ of $T$ such that
\begin{enumerate}[label=\textup{(\alph*)}]
  \item\ilb{item:arrgen-orthant-trace-leaves-interior}
    $Q\cap R$ has nonempty interior in $\operatorname{aff}(R)$;
  \item\ilb{item:arrgen-orthant-trace-leaves-germ}
    there is an $\varepsilon>0$ with $\tau_j+\sigma_j[0,\varepsilon]\subseteq[\min_jQ,\max_jQ]$ for every $j\in J$.
\end{enumerate}
Its leaves are the rectangles $L\cap R$ for the leaves $L$ of $T$ satisfying these two conditions, and $\operatorname{Tr}_{R,\sigma}(T)$ depends only on the slicing partition $\Leaf(T)$.
\end{lemma}
\begin{proof}[prf:arrgen-orthant-trace-leaves]
The root $D$ satisfies both conditions, because $\sigma$ points into $D$.
Let $(Q,i,c)$ be an internal node of $T$ such that $Q$ satisfies both conditions.
If $i\in J$, then exactly one child of $Q$ satisfies them, namely the child chosen in \lk{definition.14.8.7}{Definition\nobreakspace 14.8.7\null }.
If $i\notin J$, then a child satisfies them exactly when its intersection with $R$ has nonempty interior in $\operatorname{aff}(R)$, and these children are the ones retained there.
A node whose parent violates one of the conditions violates it too.
The description of the nodes and leaves follows by induction along $T$, and the two conditions on a leaf $L$ do not involve $T$.
\end{proof}

\begin{lemma}[Tuple-cell atlases are supported assembly atlases]
\label{lem:arrgen-orthant-trace-atlas}
Let $D$, $P$, $\cC$, $T$ and $\cA(P,\cC)$ be as in \lk{construction.14.8.9}{Construction\nobreakspace 14.8.9\null }.
\begin{enumerate}[label=\textup{(\roman*)}]
  \item\ilb{item:arrgen-orthant-trace-atlas-supported-assembly-atlases}
    The tuple cells on each listed coordinate plane are independent of the presenting tree $T$.
    The collection $\cA(P,\cC)$ is the closure of $\cC$ and the nodes of $T$ under coordinate faces and nonempty intersections, and it is a finite supported assembly atlas for $(P,\cC)$ (\lk{definition.14.8.8}{Definition\nobreakspace 14.8.8\null }).
    No member of $\cA(P,\cC)$ with a fixed coordinate, and in particular no separator, meets the interior of a leaf $L\in P$.
  \item\ilb{item:arrgen-orthant-trace-atlas-separator-support}
    Let $R\in\cA(P,\cC)$, let $x_i=c$ define a fixed coordinate or a boundary facet of $R$, and put $F=R\cap\{x_i=c\}$.
    If $c\notin\{a_i,b_i\}$, then for every binary slicing tree presenting $P$, the locus $F$ is covered by finitely many separators $Q_v\cap\{x_i=c\}$ of internal nodes $(Q_v,i,c)$ of this tree.
  \item\ilb{item:arrgen-orthant-trace-atlas-refinement}
    For a refinement chain $P_0\preceq\cdots\preceq P_q$ of slicing partitions of $D$, put $\cA_j=\cA(P_j,\Rect(P_j))$ for $0\leq j\leq q$.
    Then $\cA_q=\cA(P_q,\bigcup_{j=0}^q\Rect(P_j))$.
    For every $0\leq j\leq q$, every $R\in\cA_j$ belongs to $\cA_q$, every primitive cell $Q\in\operatorname{Prim}_d(\cA_j)$ is a union of primitive cells in $\operatorname{Prim}_d(\cA_q)$, and $\cA_q$ restricts to a supported subatlas on every member of $\cA_j$.
\end{enumerate}
\end{lemma}
\begin{proof}[prf:arrgen-orthant-trace-atlas]
For a closed coordinate rectangle $R\subseteq D$, let $J_R$ be the set of its fixed coordinates, and for $x\in R$ put
\[
  B_R(x)=\{i:x_i\in\{\min\nolimits_iR,\max\nolimits_iR\}\}\supseteq J_R,
  \qquad
  I(x)=\bigcup_{x\in L\in P}B_L(x).
\]
Let $\cB$ be the closure of $\cC$ and the nodes of $T$ under coordinate faces and nonempty intersections.

\emph{Step~1: $I(x)\subseteq J_C$ for every tuple cell $C$ and every $x\in\relint(C)$.}
Let $C$ be a tuple cell on a listed plane $H$ with fixed coordinate set $J$.
By \lk{construction.14.8.9}{Construction\nobreakspace 14.8.9\null } and \lk{section*.1732}{Definition\nobreakspace 14.6.2\null \nobreakspace\textup{{\textup  {(2)}}\null }}, $C=H\cap\bigcap_\sigma L_\sigma$ has nonempty interior in $H$, where $\sigma$ ranges over the orthants on $H\cap D$ pointing into $D$ and $L_\sigma\in P$ satisfies the conditions of \lk{lemma.14.8.10}{Lemma\nobreakspace 14.8.10\null } for $H\cap D$ and $\sigma$.
In particular, the tuple cells on $H$ are independent of $T$.
Let $x\in\relint(C)$ and $x\in L\in P$.
For every $j\in J$ choose $\sigma_j$ with $x_j+\sigma_j[0,\varepsilon]\subseteq[\min_jL,\max_jL]$ for some $\varepsilon>0$.
Then $\sigma$ points into $D$, and for $j\in J$ the $j$th intervals of $L$ and $L_\sigma$ share a nondegenerate interval.
For $i\notin J$, the $i$th interval of $L_\sigma$ is a neighbourhood of $x_i$ and the $i$th interval of $L$ contains $x_i$.
Hence $\operatorname{int}(L)\cap\operatorname{int}(L_\sigma)\neq\varnothing$, so $L=L_\sigma$ and $B_L(x)\subseteq J=J_C$.

\emph{Step~2: $B_R(x)\subseteq I(x)$ for every $R\in\cB$ and every $x\in R$.}
Every node of $T$ and every member of $\cC$ is a union of leaves in $P$, and a leaf $L$ with $x\in L\subseteq R$ satisfies $B_R(x)\subseteq B_L(x)$.
The inclusion passes to faces and intersections, because $B_F(x)=B_R(x)$ for a coordinate face $F$ of $R$ containing $x$, and $B_{R\cap R'}(x)\subseteq B_R(x)\cup B_{R'}(x)$ for $x\in R\cap R'$.
At the vertices of $R$ it shows that all endpoints of $R$ in coordinate $i$ belong to $V_i(P)$.
Hence $\cB$ is finite, and $\operatorname{aff}(R)$ is listed for every $R\in\cB$.

\emph{Step~3: if $C$ is a tuple cell and $R\in\cB$ meets $\relint(C)$, then $C\subseteq R$.}
Otherwise there are $x\in\relint(C)\cap R$ and $y\in\relint(C)\setminus R$, because $R$ is closed and $C=\overline{\relint(C)}$.
Let $z$ be the last point of the segment from $x$ to $y$ that lies in $R$.
Then $i\in B_R(z)$ for some coordinate $i$ with $x_i\neq y_i$, so $i\notin J_C$.
This contradicts $B_R(z)\subseteq I(z)\subseteq J_C$.

It follows that for every $R\in\cB$ spanning a plane $H$, the leaves of $U_H|_R$ are the tuple cells on $H$ contained in $R$.

\emph{Step~4: $\cA(P,\cC)=\cB$, and $\operatorname{Prim}_d$ consists of the leaves of the trees $U_{\operatorname{aff}(F)}|_F$ for the facets $F$ of members of $\operatorname{Prim}_{d+1}$.}
We prove the second claim together with $\operatorname{Prim}_d\subseteq\cB$ by descending induction on $d$.
The members of $\operatorname{Prim}_n=P$ are nodes of $T$.
Let $d<n$ and $\operatorname{Prim}_{d+1}\subseteq\cB$, so the facets $F$ of members of $\operatorname{Prim}_{d+1}$ belong to $\cB$.
The leaves of $U_{\operatorname{aff}(F)}|_F$ are tuple cells contained in $F$, hence belong to $\operatorname{Prim}_d$.
Conversely, let $Q\in\operatorname{Prim}_d$ and $x\in\relint(Q)$.
Then $x$ lies in a facet $F$ of a member of $\operatorname{Prim}_{d+1}$, so $Q\subseteq F$ by Step~3, and $Q$ is a leaf of $U_{\operatorname{aff}(F)}|_F$.

For every $R\in\cB$ spanning a plane $H$, each node of $U_H|_R$ is an intersection of $R$ with nodes of $T$ (\lk{lemma.14.8.10}{Lemma\nobreakspace 14.8.10\null }, \lk{construction.14.6.3}{Construction\nobreakspace 14.6.3\null }), and each separating facet is a facet of a child.
Both therefore belong to $\cB$.
This proves $\operatorname{Prim}_d\subseteq\cB$ and shows that $\cB$ is closed under all operations of \lk{construction.14.8.9}{Construction\nobreakspace 14.8.9\null }.
Hence $\cA(P,\cC)\subseteq\cB$, and the reverse inclusion holds by definition of $\cB$.

\emph{Step~5: $\operatorname{Prim}_{\dim R}(R)=\Leaf(U_{\operatorname{aff}(R)}|_R)$ for every $R\in\cB$.}
We use the following descent.
Let $A\in\operatorname{Prim}_e$ and $x\in A$ with $\abs{I(x)}>n-e$.
Then $x\notin\relint(A)$ by Step~1, so $x$ lies in a facet of $A$, and by Step~4 it lies in a member of $\operatorname{Prim}_{e-1}$ contained in this facet.

Let $m=\dim R$, let $C$ be a leaf of $U_{\operatorname{aff}(R)}|_R$, and let $x\in\relint(C)$.
Steps~1--3 give
\[
  J_R\subseteq B_R(x)\subseteq I(x)\subseteq J_C=J_R,
\]
so $\abs{I(x)}=n-m$.
Starting from a leaf in $P$ containing $x$, the descent ends at some $Q\in\operatorname{Prim}_m$ containing $x$.
Then $C\subseteq Q$ by Step~3.
Both are tuple cells on $\operatorname{aff}(R)$, so $C=Q\in\operatorname{Prim}_m(R)$.
Conversely, every member of $\operatorname{Prim}_m(R)$ is a tuple cell on $\operatorname{aff}(R)$ contained in $R$, hence a leaf of $U_{\operatorname{aff}(R)}|_R$.

\emph{Assertion~\lk{section*.1814}{\textup{{\textup  {(i)}}\null }}.}
By Step~5, $P_R=\operatorname{Prim}_{\dim R}(R)$ is a slicing partition of $R$ presented by $U_{\operatorname{aff}(R)}|_R$.
Together with Step~4 this proves \lk{section*.1807}{\textup{{\textup  {(A1)}}\null }} and \lk{section*.1808}{\textup{{\textup  {(A2)}}\null }}.
If $J_R\neq\varnothing$, then $I(x)\supseteq J_R$ is nonempty for every $x\in R$, whereas $I(x)=\varnothing$ for $x$ in the interior of a leaf in $P$.

For \lk{section*.1809}{\textup{{\textup  {(A3)}}\null }}, let $R,R'\in\cB$ with $R'\subseteq R$, let $U$ be a tree presenting $P_R$, and let $\rho$ be an orthant on $R'$ pointing into $R$.
If $\dim R'=\dim R$, then $\operatorname{Tr}_{R',\rho}(U)$ is the clipped partition of $P_R$, which equals $P_{R'}$ by Step~3.
Otherwise let $C\in P_{R'}$ and $x\in\relint(C)$.
For small $\varepsilon\geq0$ the points $x+\varepsilon\sum_{j\in J_{R'}\setminus J_R}\rho_je_j$ lie in $R$.
Since $P_R$ is finite and its members are closed and convex, one $A\in P_R$ contains all these points for sufficiently small $\varepsilon\geq0$.
Then $C\subseteq A\cap R'$ by Step~3, so $A\cap R'$ is a leaf of $\operatorname{Tr}_{R',\rho}(U)$ by \lk{lemma.14.8.10}{Lemma\nobreakspace 14.8.10\null }, applied in the free coordinates of $R$.
Hence $\operatorname{Tr}_{R',\rho}(U)\preceq P_{R'}$.

For \lk{section*.1810}{\textup{{\textup  {(A4)}}\null }}, let $R\in\cB$ and $0\leq d<\dim R$.
For every facet $F$ of a member of $\operatorname{Prim}_{d+1}(R)$ we have $P_F=\operatorname{Prim}_d(F)\subseteq\operatorname{Prim}_d(R)$.
Conversely, let $Q\in\operatorname{Prim}_d(R)$ and $x\in\relint(Q)$.
Then $J_Q\subseteq B_Q(x)\subseteq I(x)\subseteq J_Q$, so $\abs{I(x)}=n-d$.
Starting from a member of $P_R$ containing $x$, the descent gives a facet $F$ of a member of $\operatorname{Prim}_{d+1}(R)$ and a $C\in P_F$ containing $x$.
Then $Q\subseteq C$ by Step~3, and $Q=C$ because both are tuple cells on one plane.
Finally, $P_F=\Leaf(U_{\operatorname{aff}(F)}|_F)$ is the join of the partitions $\operatorname{Tr}_{F,\sigma}(T)$ over the orthants $\sigma$ on $F$ pointing into $D$, because clipping the leaves of a trace on $\operatorname{aff}(F)\cap D$ to $F$ gives the leaves of the trace on $F$ (\lk{lemma.14.8.10}{Lemma\nobreakspace 14.8.10\null }).
The same lemma replaces $T$ by every other tree presenting $P$.

\emph{Assertion~\lk{section*.1815}{\textup{{\textup  {(ii)}}\null }}.}
Let $x\in F$.
Then $i\in B_R(x)\subseteq I(x)$, so some leaf $L\in P$ containing $x$ has $c=x_i$ as an endpoint in coordinate $i$.
On the path from the root $D$ to $L$ in the given tree, the first node with this endpoint is a child of an internal node $(Q_v,i,c)$, because $c\notin\{a_i,b_i\}$.
Since $x\in L\subseteq Q_v$, the separator $Q_v\cap\{x_i=c\}$ contains $x$.
The tree has finitely many separators.

\emph{Assertion~\lk{section*.1816}{\textup{{\textup  {(iii)}}\null }}.}
The nodes of a tree presenting $P_j$ are $P_j$-rectangles, so by~\lk{section*.1814}{\textup{{\textup  {(i)}}\null }}, $\cA_j$ is the closure of $\Rect(P_j)$ under coordinate faces and nonempty intersections.
Since $\Rect(P_j)\subseteq\Rect(P_q)$ (\lk{section*.1733}{Lemma\nobreakspace 14.6.6\null \nobreakspace\textup{{\textup  {(i)}}\null }}, \lk{section*.1735}{Lemma\nobreakspace 14.6.6\null \nobreakspace\textup{{\textup  {(iii)}}\null }}), it follows that $\bigcup_j\Rect(P_j)=\Rect(P_q)$ and $\cA_j\subseteq\cA_q$.
Hence every $Q\in\operatorname{Prim}_d(\cA_j)$ is a member of $\cA_q$ and is the union of the primitive $d$-cells of $\cA_q$ contained in it, and $\cA_q$ has a supported subatlas on every member of $\cA_j$ (\lk{definition.14.8.8}{Definition\nobreakspace 14.8.8\null }).
\end{proof}

\begin{hypothesis}[Normal families on a rectangle]
\label{hyp:arrgen-normal-rectangle}
Let $n\geq1$, $0\leq r\leq n$, and $k\geq0$, let $K$ be a parameter polytope, let $D=\prod_{j=1}^n[a_j,b_j]\subset\R^n$ be a full-dimensional closed rectangle, and let $E\in\Norm^{\geq r}_{n,k}(K)$ on $D$ (\lk{convention.14.3.3}{Convention\nobreakspace 14.3.3\null }), with unmarked continuation $E^{\mathrm{unm}}$ (\lk{construction.14.3.7}{Construction\nobreakspace 14.3.7\null }).
\end{hypothesis}

\begin{lemma}[The unmarked continuation on a rectangle]
\label{lem:arrgen-unmarked-restriction}
Let $E\in\Norm^{\geq r}_{n,k}(K)$ on $D=\prod_{j=1}^n[a_j,b_j]$, with $E^{\mathrm{unm}}$, be as in \lk{hypothesis.14.8.12}{Hypothesis\nobreakspace 14.8.12\null }, formed with collar width $\delta$, and put $h_j=(b_j-a_j)/2$.
\begin{enumerate}[label=\textup{(\roman*)}]
  \item\ilb{item:arrgen-unmarked-restriction-germ}
    The partition $E^{\mathrm{unm}}$ is a coordinate-flag row germ (\lk{definition.13.4.5}{Definition\nobreakspace 13.4.5\null }), and its strata have relative spatial dimension at least $r$.
  \item\ilb{item:arrgen-unmarked-restriction-exterior}
    For every $1\leq i\leq n$ and $e\in\{a_i,b_i\}$, two points of the domain of $E^{\mathrm{unm}}$ that differ only in their $i$th coordinates, both in $(e-\delta h_i,e+\delta h_i)$, belong to the same stratum of $E^{\mathrm{unm}}$.
  \item\ilb{item:arrgen-unmarked-restriction-restriction}
    For every closed coordinate subrectangle $Q\subseteq D$, we have $E\|_Q=E^{\mathrm{unm}}\|_Q$ (\lk{notation.14.3.4}{Notation\nobreakspace 14.3.4\null }).
  \item\ilb{item:arrgen-unmarked-restriction-base-change}
    The restriction of $E^{\mathrm{unm}}$ to $D\times\DSt{k}\times K$ does not depend on $\delta$.
    For every row-preserving PL map $g\colon\DSt{\ell}\times K'\to\DSt{k}\times K$ (\lk{definition.13.3.1}{Definition\nobreakspace 13.3.1\null }), we have $(g^*E)^{\mathrm{unm}}=g^*(E^{\mathrm{unm}})$ over $D$.
\end{enumerate}
\end{lemma}
\begin{proof}[prf:arrgen-unmarked-restriction]
We use the coordinates of $D^n$ (\lk{convention.14.3.3}{Convention\nobreakspace 14.3.3\null }), in which $h_j=1$ and $E^{\mathrm{unm}}=(\beta_\delta^n\times\id)^*E^\circ$ (\lk{construction.14.3.7}{Construction\nobreakspace 14.3.7\null }).

\emph{Assertion~\lk{section*.1818}{\textup{{\textup  {(i)}}\null }}.}
The collar stretch pulls $E^\circ$ back to a flagged-stratified partition of $\R^n\times\DSt{k}\times K$ of threshold $r$ (\lk{definition.13.8.7}{Definition\nobreakspace 13.8.7\null }, \lk{proposition.13.5.3}{Proposition\nobreakspace 13.5.3\null }, \lk{lemma.13.5.4}{Lemma\nobreakspace 13.5.4\null }), and $E^{\mathrm{unm}}$ is its restriction to an open subset (\lk{section*.1467}{Lemma\nobreakspace 13.4.45\null \nobreakspace\textup{{\textup  {(ii)}}\null }}).

\emph{Assertion~\lk{section*.1819}{\textup{{\textup  {(ii)}}\null }}.}
For each sign $\epsilon$, the homeomorphism $\beta_\delta$ maps $\{1-\delta<\epsilon x_i<1+\delta\}$ into $\{1-\delta<\epsilon x_i<1\}$ (\lk{construction.13.8.12}{Construction\nobreakspace 13.8.12\null }), where the strata of $E^\circ$ are constant in $x_i$ by the facet collars of $E$ (\lk{definition.13.8.6}{Definition\nobreakspace 13.8.6\null }).

\emph{Assertion~\lk{section*.1820}{\textup{{\textup  {(iii)}}\null }}.}
On each open face of $D$, the stretch $\beta_\delta$ replaces the zero collar depths by fixed positive depths and moves the remaining coordinates only within their collars.
Hence $E=E^{\mathrm{unm}}\|_D$ by the simultaneous collar products of $E$ (\lk{lemma.13.8.8}{Lemma\nobreakspace 13.8.8\null }).
Each open face of $Q$ lies in an open face of $D$, and component restrictions compose (\lk{section*.1381}{Lemma\nobreakspace 13.3.3\null \nobreakspace\textup{{\textup  {(i)}}\null }}), so $E\|_Q=E^{\mathrm{unm}}\|_Q$.

\emph{Assertion~\lk{section*.1821}{\textup{{\textup  {(iv)}}\null }}.}
Let $0<\delta'\leq\delta$ be two collar widths of $E$.
The stretches $\beta_{\delta'}$ and $\beta_\delta$ agree on $[-1+\delta,1-\delta]$, and for each sign $\epsilon$ both map $\{1-\delta<\epsilon x_i\leq1\}$ into $\{1-\delta<\epsilon x_i<1\}$.
Changing one coordinate at a time in these collars preserves the strata of $E^\circ$, so $\beta_{\delta'}^n$ and $\beta_\delta^n$ pull $E^\circ$ back to the same partition over $D$.
The base change $g^*E$ is normal and admits the collar width $\delta$ (\lk{section*.1553}{Theorem\nobreakspace 13.9.1\null \nobreakspace\textup{{\textup  {(iv)}}\null }}, \lk{section*.1537}{Lemma\nobreakspace 13.8.10\null \nobreakspace\textup{{\textup  {(i)}}\null }}), and base change commutes with restriction to the open cube and with the spatial map $\beta_\delta^n$ (\lk{section*.1384}{Lemma\nobreakspace 13.3.3\null \nobreakspace\textup{{\textup  {(iv)}}\null }}).
\end{proof}

\begin{definition}[Strong separators]
\label{def:arrgen-strong-separators}
Let $E\in\Norm^{\geq r}_{n,k}(K)$ on $D=\prod_{j=1}^n[a_j,b_j]$, with $E^{\mathrm{unm}}$, be as in \lk{hypothesis.14.8.12}{Hypothesis\nobreakspace 14.8.12\null }, and let $K_0\subseteq K$.
A function on $K_0$ is called PL if it is the restriction of a PL function on a polyhedral neighbourhood of $K_0$ in $K$.
Let $Q(p)\subseteq D$, $p\in K_0$, be a family of closed coordinate rectangles with PL endpoints, and let $c\colon K_0\to(a_i,b_i)$ be PL.
Put $H=\{(x,p)\in D\times K_0:x_i=c(p)\}$.
The moving separator $S=\{(x,p)\in H:x\in Q(p)\}$ in coordinate $i$ at level $c$ is \emph{strong} for $E$ over $K_0$ if there exist a moving closed rectangle
\[
  \widehat S=\bigl\{(x,p)\in H:x_j\in[\widehat u_j(p),\widehat v_j(p)]\text{ for }j\neq i\bigr\}
\]
with PL endpoints, containing $S$ in its interior relative to $H$, and a constant $\delta>0$ with $a_i+\delta<c(p)<b_i-\delta$ for every $p\in K_0$ such that, putting $\widehat S_k=\{(x,t,p):(x,p)\in\widehat S,\ t\in\DSt{k}\}$, the map
\[
  \widehat S_k\times(-\delta,\delta)_i\longrightarrow D\times\DSt{k}\times K_0,
  \qquad
  (x,t,p,u)\longmapsto(x+ue_i,t,p)
\]
pulls $E^{\mathrm{unm}}$ back to the product partition $(E^{\mathrm{unm}}|_{\widehat S_k})\times(-\delta,\delta)_i$ (\lk{definition.13.2.9}{Definition\nobreakspace 13.2.9\null }, \lk{notation.13.2.10}{Notation\nobreakspace 13.2.10\null }).
If $Q$ and $c$ are constant on $K_0$ and these conditions hold with a constant enlargement $\widehat S=\bigl(\prod_{j\neq i}[\widehat u_j,\widehat v_j]\times\{c\}_i\bigr)\times K_0$, we call $S=Q\cap\{x_i=c\}$ a \emph{fixed strong separator} for $E$ over $K_0$.
\end{definition}

\begin{definition}[Finite rectangular carrier systems]
\label{def:arrgen-carrier-systems}
Let $E\in\Norm^{\geq r}_{n,k}(K)$ on $D=\prod_{j=1}^n[a_j,b_j]$, with $E^{\mathrm{unm}}$, be as in \lk{hypothesis.14.8.12}{Hypothesis\nobreakspace 14.8.12\null }.
\begin{enumerate}[label=\textup{(\arabic*)}]
  \item\ilb{item:arrgen-strong-carrier-systems-finite-rectangular}
    A \emph{finite rectangular carrier system} $\cS$ on $D$ is a finite collection of closed coordinate subrectangles of $D$ closed under coordinate faces and nonempty intersections.
  \item\ilb{item:arrgen-strong-carrier-systems-simultaneous-collar-products-active-constraints}
    For a member $Q\in\cS$ and a point $x\in Q$, the \emph{total active coordinate set} $J\subseteq\{1,\ldots,n\}$ of $Q$ at $x$ is the union of the coordinates fixed on $Q$ and the coordinates of the boundary facets of $Q$ containing $x$.
    The system $\cS$ is \emph{strong} for $E$ over $K$ if:
    \begin{enumerate}[label=\textup{(\alph*)}]
      \item for every $Q\in\cS$ and every coordinate equation $x_i=c$ defining a fixed coordinate or boundary facet of $Q$, writing $F=Q\cap\{x_i=c\}$ (with $F=Q$ when $x_i$ is fixed on $Q$), either $c\in\{a_i,b_i\}$ (an exterior face of $D$) or $F$ is contained in a fixed strong separator for $E$ over $K$ in coordinate $i$ at level $c$ (\lk{definition.14.8.14}{Definition\nobreakspace 14.8.14\null });
      \item for every $Q\in\cS$ and every $x\in Q$ with total active coordinate set $J$, there exist positive widths $(\delta_j)_{j\in J}$ such that $E^{\mathrm{unm}}$ over $\DSt{k}\times K$ splits on a neighbourhood of $\{x\}\times\DSt{k}\times K$ in $D\times\DSt{k}\times K$ as a simultaneous product along $\prod_{j\in J}I_j$, where
      \[
        I_j=
        \left\{\begin{equations*}[l'l][t]
          (-\delta_j,\delta_j), & \text{if }x_j\in(a_j,b_j),\\
          {[}0,\delta_j), & \text{if }x_j=a_j,\\
          (-\delta_j,0], & \text{if }x_j=b_j.
        \end{equations*}\right.
      \]
    \end{enumerate}
\end{enumerate}
\end{definition}

\begin{proposition}[Dimension thresholds of strong carrier systems]
\label{prop:arrgen-carrier-thresholds}
Let $E\in\Norm^{\geq r}_{n,k}(K)$ on $D=\prod_{i=1}^n[a_i,b_i]$, with $E^{\mathrm{unm}}$, be as in \lk{hypothesis.14.8.12}{Hypothesis\nobreakspace 14.8.12\null }, and let $\cS$ be a strong finite rectangular carrier system for $E$ over $K$ (\lk{definition.14.8.15}{Definition\nobreakspace 14.8.15\null }).
Let $Q\in\cS$ fix coordinate set $J_Q\subseteq\{1,\ldots,n\}$, let $(x_0,t_0,p_0)\in Q\times\DSt{k}\times K$ have active boundary coordinate set $L\subseteq\{1,\ldots,n\}\setminus J_Q$ on $\partial Q$, and put $J=J_Q\cup L$.
Then for every $0\leq j\leq k$ and every stratum $A$ of $E^{\mathrm{unm}}$ over $\Row_j^k\times K$ whose closure contains $(x_0,t_0,p_0)$, writing $b$ for the relative spatial dimension of $A$:
\begin{enumerate}[label=\textup{(\roman*)}]
  \item\ilb{item:arrgen-carrier-thresholds-bound}
    one has
    \[
      b\geq\max\{r,\,n-\min J+1\}
      \qquad\bigl(b\geq r\text{ if }J=\varnothing\bigr);
    \]
  \item\ilb{item:arrgen-carrier-thresholds-suffix}
    one has $J\subseteq\{n-b+1,\ldots,n\}$ and $b-\abs{J_Q}\geq r_{J_Q}$ (\lk{convention.14.3.3}{Convention\nobreakspace 14.3.3\null }).
\end{enumerate}
\end{proposition}
\begin{proof}[prf:arrgen-carrier-thresholds]
Fix $0\leq j\leq k$ and let $A$ be a stratum of $E^{\mathrm{unm}}$ over $\Row_j^k\times K$ of relative spatial dimension $b$ with $(x_0,t_0,p_0)\in\overline A$.
By \lk{section*.1818}{Lemma\nobreakspace 14.8.13\null \nobreakspace\textup{{\textup  {(i)}}\null }}, $b\geq r$.
If $J=\varnothing$, then $r_{J_Q}=r_\varnothing=r$ (\lk{convention.14.3.3}{Convention\nobreakspace 14.3.3\null }) and both clauses hold.

Assume $J\neq\varnothing$.
By \lk{section*.1824}{Definition\nobreakspace 14.8.15\null \nobreakspace\textup{{\textup  {(2)}}\null }}, there is a relatively open box $V\subseteq D$ around $x_0$ such that $E^{\mathrm{unm}}$ splits over $V\times\DSt{k}\times K$ as a simultaneous product along $\prod_{i\in J}I_i$.
Choose a point $(x_1,t_1,p_1)\in A$ close to $(x_0,t_0,p_0)$.
In the coordinates $m$ with $x_{0,m}\in\{a_m,b_m\}$, move $x_1$ slightly into $(a_m,b_m)$.
By \lk{section*.1819}{Lemma\nobreakspace 14.8.13\null \nobreakspace\textup{{\textup  {(ii)}}\null }}, the resulting point $(x_2,t_1,p_1)$ still lies in $A$, and for $(x_1,t_1,p_1)$ close enough to $(x_0,t_0,p_0)$ we may choose $x_2$ in the interior of $V$.
By the product structure, for every $i\in J$ the stratum $A$ contains a nonconstant open segment through $(x_2,t_1,p_1)$ in the direction $e_i$.

By \lk{lemma.13.2.20}{Lemma\nobreakspace 13.2.20\null }, the projection $(\last_b x,\pr_{\DSt{k}\times K})|_A$ is locally injective, which forces $i\in\{n-b+1,\ldots,n\}$ for every $i\in J$.
Hence $J\subseteq\{n-b+1,\ldots,n\}$ and $b\geq n-\min J+1$, which together with $b\geq r$ proves~\lk{section*.1825}{\textup{{\textup  {(i)}}\null }}.
If $J_Q\neq\varnothing$, then $\min J\leq\min J_Q$, so $b\geq\max\{r,n-\min J_Q+1\}=r_{J_Q}+\abs{J_Q}$ (\lk{notation.13.6.5}{Notation\nobreakspace 13.6.5\null }).
This proves~\lk{section*.1826}{\textup{{\textup  {(ii)}}\null }}.
\end{proof}

\begin{lemma}[Overlays of strong partitions]
\label{lem:arrgen-strong-overlay-admission}
Let $E\in\Norm^{\geq r}_{n,k}(K)$ on $D=\prod_{i=1}^n[a_i,b_i]$ be as in \lk{hypothesis.14.8.12}{Hypothesis\nobreakspace 14.8.12\null }.
\begin{enumerate}[label=\textup{(\roman*)}]
  \item\ilb{item:arrgen-strong-overlay-admission-slicing-overlays-satisfy-carrier-conditions}
    Let $P_1,\ldots,P_m$ be slicing partitions of $D$ with presenting binary slicing trees $T_1,\ldots,T_m$ such that every separator $Q\cap\{x_i=c\}$ of an internal node $(Q,i,c)$ of some $T_s$ (\lk{section*.1731}{Definition\nobreakspace 14.6.2\null \nobreakspace\textup{{\textup  {(1)}}\null }}) is strong for $E$ over $K$ (\lk{definition.14.8.14}{Definition\nobreakspace 14.8.14\null }).
    Let $\cS$ be the smallest finite rectangular carrier system on $D$ containing the tuple-cell atlas $\cA(P_1\vee\cdots\vee P_m,\bigcup_{s=1}^m\Rect(P_s))$ (\lk{construction.14.8.9}{Construction\nobreakspace 14.8.9\null }).
    Then $\cS$ is strong for $E$ over $K$ (\lk{definition.14.8.15}{Definition\nobreakspace 14.8.15\null }), and every fixed-coordinate or boundary-facet locus $F=Q\cap\{x_i=c\}$ of a member $Q\in\cS$ (taking $F=Q$ when $x_i$ is fixed on $Q$) either lies in $\partial D$ ($c\in\{a_i,b_i\}$) or is covered by finitely many original separators of $T_1,\ldots,T_m$ having the same coordinate $i$ and level $c$.
  \item\ilb{item:arrgen-strong-overlay-admission-restriction-admissible-carriers-preserves-normality}
    For every strong finite rectangular carrier system $\cS$ for $E$ over $K$ and every $Q\in\cS$ fixing coordinate set $J$, under the ordered affine identification $Q\cong D^{n-\abs{J}}$ (\lk{convention.14.3.3}{Convention\nobreakspace 14.3.3\null }), the face-refined restriction (\lk{notation.14.3.4}{Notation\nobreakspace 14.3.4\null }) satisfies
    \[
      E\|_Q\in\Norm^{\geq r_J}_{n-\abs{J},k}(K).
    \]
\end{enumerate}
\end{lemma}
\begin{proof}[prf:arrgen-strong-overlay-admission]
We write $\mathcal U=E^{\mathrm{unm}}$.

\emph{Assertion~\lk{section*.1828}{\textup{{\textup  {(i)}}\null }}.}
Put $P=P_1\vee\cdots\vee P_m$ and $\cC=\bigcup_{s=1}^m\Rect(P_s)$.
Iteratively grafting clipped trees of $T_2,\ldots,T_m$ onto the leaves of $T_1$ yields a binary slicing tree $T$ presenting $P$ whose separators are each contained in an original separator of some $T_s$ with the same coordinate and level (\lk{section*.1734}{Lemma\nobreakspace 14.6.6\null \nobreakspace\textup{{\textup  {(ii)}}\null }}), and $\cC\subseteq\Rect(P)$ (\lk{section*.1735}{Lemma\nobreakspace 14.6.6\null \nobreakspace\textup{{\textup  {(iii)}}\null }}).
The finite collection $\cA(P,\cC)$ is closed under coordinate faces and nonempty intersections (\lk{section*.1814}{Lemma\nobreakspace 14.8.11\null \nobreakspace\textup{{\textup  {(i)}}\null }}), so $\cS=\cA(P,\cC)$.
Let $x_i=c$ with $a_i<c<b_i$ define a fixed coordinate or boundary facet of $Q\in\cS$, and put $F=Q\cap\{x_i=c\}$.
By \lk{section*.1815}{Lemma\nobreakspace 14.8.11\null \nobreakspace\textup{{\textup  {(ii)}}\null }}, $F$ is covered by finitely many original separators $S_v$ of $T_1,\ldots,T_m$ in coordinate $i$ at level $c$.

Put $H=D\cap\{x_i=c\}$, and choose moving strong enlargements $\widehat S_v\subseteq H\times K$ and constant widths $\delta_v>0$ for the separators $S_v\times K$ (\lk{definition.14.8.14}{Definition\nobreakspace 14.8.14\null }).
Set $\delta=\min_v\delta_v>0$, so that $a_i+\delta<c<b_i-\delta$.
Let $U\subseteq H\times K$ be the union of the interiors of $\widehat S_v$ relative to $H\times K$.
Since $F\subseteq\bigcup_v S_v$, the open subset $U$ of $H\times K$ contains the compact set $F\times K$ (\lk{definition.11.2.39}{Definition\nobreakspace 11.2.39\null }).
Because $(H\times K)\setminus U$ is compact and disjoint from $F\times K$, there exists $\eta>0$ such that the closed coordinate rectangle
\[
  F^{[\eta]}=\bigl\{z\in H:\operatorname{dist}_\infty(z,F)\leq\eta\bigr\}
\]
satisfies $F^{[\eta]}\times K\subseteq U\subseteq\bigcup_v\widehat S_v$.
For every $(z,t,p)\in F^{[\eta]}\times\DSt{k}\times K$, picking $v$ with $(z,p)\in\widehat S_v$ shows that the segment $\{z+ue_i:u\in(-\delta,\delta)\}\times\{(t,p)\}$ lies inside a single stratum of $\mathcal U$.
Consequently, for every stratum $A$ of $\mathcal U$, its preimage under $(z,t,p,u)\mapsto(z+ue_i,t,p)$ on $F^{[\eta]}\times\DSt{k}\times K\times(-\delta,\delta)$ equals $(A\cap(F^{[\eta]}\times\DSt{k}\times K))\times(-\delta,\delta)$.
Since $(-\delta,\delta)$ is connected, taking connected components yields the equality of partitions
\[
  \bigl((z,t,p,u)\mapsto(z+ue_i,t,p)\bigr)^*\mathcal U
  =\bigl(\mathcal U|_{F^{[\eta]}\times\DSt{k}\times K}\bigr)\times(-\delta,\delta)_i.
\]
Hence $F$ is a fixed strong separator for $E$ over $K$ in coordinate $i$ at level $c$, with constant enlargement $F^{[\eta]}\times K$ and width $\delta$.

Now let $Q\in\cS$ and let $x\in Q$ have total active coordinate set $J$.
For every $i\in J$, the strong separator just constructed, or \lk{section*.1819}{Lemma\nobreakspace 14.8.13\null \nobreakspace\textup{{\textup  {(ii)}}\null }} if $x_i\in\{a_i,b_i\}$, gives a neighbourhood of $x$ in $D$ over which the strata of $\mathcal U$ are constant along segments in the direction $e_i$, uniformly over $\DSt{k}\times K$.
Choose a coordinate box in $D$ around $x$ contained in all these neighbourhoods, with intervals $I_i$ in the coordinates $i\in J$ as in \lk{section*.1824}{Definition\nobreakspace 14.8.15\null \nobreakspace\textup{{\textup  {(2)}}\null }}.
Changing the coordinates in $J$ one at a time and taking connected components shows that $\mathcal U$ splits on this box as a simultaneous product along $\prod_{i\in J}I_i$.
Hence $\cS$ is strong for $E$ over $K$.

\emph{Assertion~\lk{section*.1829}{\textup{{\textup  {(ii)}}\null }}.}
Put $d=n-\abs{J}$.
By \lk{section*.1820}{Lemma\nobreakspace 14.8.13\null \nobreakspace\textup{{\textup  {(iii)}}\null }}, $E\|_Q=\mathcal U\|_Q$.

Suppose first that $d=0$, so $Q=\{x_0\}$ and $J=\{1,\ldots,n\}$.
By \lk{section*.1825}{Proposition\nobreakspace 14.8.16\null \nobreakspace\textup{{\textup  {(i)}}\null }}, every stratum of $\mathcal U$ meeting $\{x_0\}\times\Row_j^k\times K$ has relative spatial dimension $n$.
Such a stratum is open in $\R^n\times\Row_j^k\times K$ (\lk{section*.1818}{Lemma\nobreakspace 14.8.13\null \nobreakspace\textup{{\textup  {(i)}}\null }}, \lk{definition.13.4.5}{Definition\nobreakspace 13.4.5\null }), so it meets the connected space $\{x_0\}\times\Row_j^k\times K$ in an open subset.
Hence $E\|_Q$ is the row stratification of $\{x_0\}\times\DSt{k}\times K$, the element of $\Norm^{\geq0}_{0,k}(K)$.

Now let $d>0$.
We verify the conditions of \lk{definition.13.8.7}{Definition\nobreakspace 13.8.7\null }.

\emph{Step~1: $E\|_Q$ admits uniform facet collars.}
Write $Q=\prod_{j=1}^n[u_j,v_j]$, with $u_j<v_j$ for every $j\notin J$.
For each facet $G$ of $Q$, let $i(G)\notin J$ be the coordinate fixed on $G$ and let $\nu_G\in\{e_{i(G)},-e_{i(G)}\}$ be its inward unit normal.
By \lk{section*.1824}{Definition\nobreakspace 14.8.15\null \nobreakspace\textup{{\textup  {(2)}}\null }} and the compactness of $G$, there exists a width $0<w_G\leq v_{i(G)}-u_{i(G)}$ such that for every $(y,t,p)\in G\times\DSt{k}\times K$, the points $(y+u\nu_G,t,p)$ with $0\leq u<w_G$ lie in $Q\times\DSt{k}\times K$ and in a single stratum of $\mathcal U$.
Define the collar width
\[
  \delta=\min_G\min\biggl\{\frac12,\,\frac{2w_G}{v_{i(G)}-u_{i(G)}}\biggr\}\in(0,1),
\]
and for each facet $G$ put $w'_G=\delta(v_{i(G)}-u_{i(G)})/2$.
Then $0<w'_G\leq w_G$ and $w'_G\leq(v_{i(G)}-u_{i(G)})/4<v_{i(G)}-u_{i(G)}$.
Hence, for every $(y,t,p)\in G\times\DSt{k}\times K$, the half-open segment $\{(y+u\nu_G,t,p):0\leq u<w'_G\}$ lies in $Q\times\DSt{k}\times K$ and in a single stratum of $\mathcal U$, while the open faces of $Q$ separate $u=0$ from $0<u<w'_G$.
Taking connected components identifies the pullback of $\mathcal U\|_Q$ along $(y,u,t,p)\mapsto(y+u\nu_G,t,p)$ on $G\times[0,w'_G)\times\DSt{k}\times K$ with $(\mathcal U\|_G)\times[0,w'_G)_{\mathrm{st}}$ (\lk{section*.1381}{Lemma\nobreakspace 13.3.3\null \nobreakspace\textup{{\textup  {(i)}}\null }}).
Under the ordered affine identification $Q\cong D^d=[-1,1]^d$ (\lk{convention.14.3.3}{Convention\nobreakspace 14.3.3\null }), the interval $[0,w'_G)$ in coordinate $i(G)$ rescales by $2/(v_{i(G)}-u_{i(G)})$ onto $[0,\delta)$, so $E\|_Q=\mathcal U\|_Q$ admits uniform facet collars of width $\delta$ (\lk{definition.13.8.6}{Definition\nobreakspace 13.8.6\null }).

\emph{Step~2: $E\|_Q$ is a substratification of $Q\times\DSt{k}\times K$.}
Let $(x,t,p)\in Q\times\DSt{k}\times K$, let $L\subseteq\{1,\ldots,n\}\setminus J$ be the active boundary coordinate set of $Q$ at $x$, and let $b$ be the relative spatial dimension of the stratum of $\mathcal U$ through this point.
By \lk{section*.1457}{Theorem\nobreakspace 13.4.39\null \nobreakspace\textup{{\textup  {(i)}}\null }}, a neighbourhood of the point in $\mathcal U$ is a product $M\times V$ with $M\in\PLStrat$ and $V\subseteq\R^b\times K$ relatively open and convex, whose second projection is $(\last_bx,p)$.
By \lk{section*.1826}{Proposition\nobreakspace 14.8.16\null \nobreakspace\textup{{\textup  {(ii)}}\null }}, the coordinates in $J\cup L$ are among the last $b$.
Shrink $M$ and $V$ so that all inactive inequalities of $Q$ hold strictly.
Then $Q$ fixes the coordinates in $J$ of $V$ and restricts those in $L$ to half-intervals with marked endpoint, so $\mathcal U\|_Q$ is near $(x,t,p)$ isomorphic to
\[
  M\times V'\times[0,\varepsilon)_{\mathrm{st}}^L
\]
for a convex relatively open $V'\subseteq\R^{b-\abs{J\cup L}}\times K$.
This product belongs to $\PLStrat$ (\lk{lemma.11.2.36}{Lemma\nobreakspace 11.2.36\null }, \lk{lemma.11.2.37}{Lemma\nobreakspace 11.2.37\null }, \lk{section*.1321}{Proposition\nobreakspace 11.4.3\null \nobreakspace\textup{{\textup  {(i)}}\null }}, \lk{section*.1325}{Lemma\nobreakspace 11.4.8\null \nobreakspace\textup{{\textup  {(i)}}\null }}).
Cutting a compatible geometric triangulation of $\mathcal U$ by the coordinate hyperplanes of $Q$ and its faces, then subdividing the resulting cells, gives a triangulation of $Q\times\DSt{k}\times K$ compatible with the strata of $\mathcal U$ and the open faces of $Q$ (\lk{lemma.11.1.15}{Lemma\nobreakspace 11.1.15\null }, \lk{section*.1240}{Lemma\nobreakspace 11.1.13\null \nobreakspace\textup{{\textup  {(i)}}\null }}, \lk{proposition.A.11.5}{Proposition\nobreakspace A.11.5\null }, \lk{proposition.A.11.13}{Proposition\nobreakspace A.11.13\null }).
Hence $\mathcal U\|_Q\in\PLStrat$ by \lk{lemma.11.3.11}{Lemma\nobreakspace 11.3.11\null }, and it refines the open faces of $Q$ and the rows.

\emph{Step~3: $E\|_Q$ is flagged-stratified of threshold $r_J$ over $\relint(Q)$.}
Let $x\in\relint(Q)$ and keep the notation of Step~2, so $L=\varnothing$.
In a row chart of $\mathcal U$ at $(x,t,p)$ (\lk{section*.1818}{Lemma\nobreakspace 14.8.13\null \nobreakspace\textup{{\textup  {(i)}}\null }}, \lk{definition.13.2.16}{Definition\nobreakspace 13.2.16\null }), shrink the base to a product box and truncate the cone so that all inequalities of $Q$ in its free coordinates hold strictly.
The truncated cone is again a full cone with the same labels (\lk{lemma.11.2.24}{Lemma\nobreakspace 11.2.24\null }).
Fixing the coordinates in $J$ of the base gives a row chart of $\mathcal U\|_Q$ over the last $b-\abs{J}$ free coordinates of $Q$.
By Step~2 and \lk{corollary.13.4.44}{Corollary\nobreakspace 13.4.44\null }, the restriction of $E\|_Q$ to $\relint(Q)$ is flagged-stratified, and its threshold is $r_J$ because $b-\abs{J}\geq r_J$ (\lk{section*.1826}{Proposition\nobreakspace 14.8.16\null \nobreakspace\textup{{\textup  {(ii)}}\null }}, \lk{lemma.13.2.17}{Lemma\nobreakspace 13.2.17\null }).
\end{proof}

\begin{definition}[Strong slicing partitions]
\label{def:arrgen-strong-partitions}
Let $E\in\Norm^{\geq r}_{n,k}(K)$ on $D$ be as in \lk{hypothesis.14.8.12}{Hypothesis\nobreakspace 14.8.12\null }, and let $K_0\subseteq K$.
A slicing partition $P$ of $D$ is \emph{strong} for $E$ over $K_0$ if it is presented by a binary slicing tree all of whose separators are fixed strong separators for $E$ over $K_0$ (\lk{definition.14.8.14}{Definition\nobreakspace 14.8.14\null }).
If $K=\Delta^p$, a moving slicing partition of $D$ over $\Delta^p$ (\lk{definition.14.6.12}{Definition\nobreakspace 14.6.12\null }) is \emph{strong} for $E$ if it is presented by a moving slicing tree all of whose separators are strong for $E$ over $\Delta^p$.
\end{definition}

\begin{lemma}[Strong separators and normal segments]
\label{lem:arrgen-strong-segments}
Let $E\in\Norm^{\geq r}_{n,k}(K)$ on $D=\prod_{j=1}^n[a_j,b_j]$ be as in \lk{hypothesis.14.8.12}{Hypothesis\nobreakspace 14.8.12\null }, and let $K_0\subseteq K$.
\begin{enumerate}[label=\textup{(\roman*)}]
  \item\ilb{item:arrgen-strong-segments-criterion}
    A moving separator $S$ in coordinate $i$ at level $c$ over $K_0$ is strong for $E$ if and only if there are $\widehat S$ and $\delta$ as in \lk{definition.14.8.14}{Definition\nobreakspace 14.8.14\null } such that, for every $(x,p)\in\widehat S$ and $t\in\DSt{k}$, the segment $\{(x+ue_i,t,p):\abs{u}<\delta\}$ lies in a single stratum of $E$.
    If $K_0$ is compact and $S$ is constant over $K_0$, then $S$ is strong if and only if it is a fixed strong separator.
  \item\ilb{item:arrgen-strong-segments-transport}
    Let $K_0$ be compact, let $D'=\prod_{j=1}^n[a'_j,b'_j]\subset\R^n$ be a full-dimensional closed rectangle, let $h\colon D'\times K\xrightarrow{\cong}D\times K$, $h(x,p)=(h_1(x_1,p),\ldots,h_n(x_n,p),p)$, be a jointly PL homeomorphism over $K$ strictly increasing in each $x_j$, and set $H(x,t,p)=(h_1(x_1,p),\ldots,h_n(x_n,p),t,p)$.
    A moving separator $S'$ on $D'$ over $K_0$ is strong for $H^*E$ if and only if $h(S')$ is strong for $E$.
  \item\ilb{item:arrgen-strong-segments-splitting}
    Let $Q=\prod_{j=1}^n[u_j,v_j]\subseteq D$ be a closed coordinate rectangle, let $u_i<c<v_i$, and put $Q^-=Q\cap\{x_i\leq c\}$ and $Q^+=Q\cap\{x_i\geq c\}$.
    Suppose that $Q\cap\{x_i=c\}$ is contained in a fixed strong separator for $E$ over $K$ in coordinate $i$ at level $c$ and that $E\|_{Q^-}$ and $E\|_{Q^+}$ are normal families in the free coordinates of $Q$.
    Then $E\|_Q$ is their normal facet gluing along $x_i=c$ (\lk{section*.1650}{Construction\nobreakspace 14.3.5\null \nobreakspace\textup{{\textup  {(2)}}\null }}).
\end{enumerate}
\end{lemma}
\begin{proof}[prf:arrgen-strong-segments]
\emph{Assertion~\lk{section*.1831}{\textup{{\textup  {(i)}}\null }}.}
Let $\widehat S$ and $\delta$ be as in \lk{definition.14.8.14}{Definition\nobreakspace 14.8.14\null }.
Since $a_i+\delta<c(p)<b_i-\delta$, each segment lies in one open coordinate face of $D$.
As $E=E^{\mathrm{unm}}\|_D$ (\lk{section*.1820}{Lemma\nobreakspace 14.8.13\null \nobreakspace\textup{{\textup  {(iii)}}\null }}), it lies in a single stratum of $E$ if and only if it lies in a single stratum of $E^{\mathrm{unm}}$.
If this holds for every segment, then the preimage in $\widehat S_k\times(-\delta,\delta)_i$ of every stratum of $E^{\mathrm{unm}}$ has the form $R\times(-\delta,\delta)$ with $R\subseteq\widehat S_k$, and its connected components are the products of those of $R$ with $(-\delta,\delta)$.
This is the product partition of \lk{definition.14.8.14}{Definition\nobreakspace 14.8.14\null }.
Conversely, every stratum of a product partition contains the segments that it meets.
If $K_0$ is compact and $S=S_0\times K_0$, then $\widehat S$ contains $\widehat S_0\times K_0$ for a closed rectangle $\widehat S_0$ with $S_0$ in its relative interior, which is a constant enlargement.

\emph{Assertion~\lk{section*.1832}{\textup{{\textup  {(ii)}}\null }}.}
If $K_0=\varnothing$, both sides hold vacuously; assume $K_0\neq\varnothing$.
The inverse $h^{-1}\colon D\times K\xrightarrow{\cong}D'\times K$ also acts separately and strictly increasingly in each coordinate, and $(H^{-1})^*(H^*E)=E$ (\lk{section*.1381}{Lemma\nobreakspace 13.3.3\null \nobreakspace\textup{{\textup  {(i)}}\null }}), so by symmetry it suffices to show that $h(S')$ is strong for $E$ if $S'$ is strong for $H^*E$.
Let $\widehat S'$ and $\delta'>0$ be a strong enlargement and width for $S'$, in coordinate $i$ at level $c'\colon K_0\to(a'_i,b'_i)$.
Set $c(p)=h_i(c'(p),p)$ for $p\in K_0$.
Because $h_i(-,p)$ is a strictly increasing PL homeomorphism $[a'_i,b'_i]\xrightarrow{\cong}[a_i,b_i]$ and $h$ acts separately in each coordinate, $c\colon K_0\to(a_i,b_i)$ is PL and $h(\widehat S')$ is a moving closed rectangle with PL endpoints in $H_c=\{(y,p)\in D\times K_0:y_i=c(p)\}$ containing $h(S')$ in its interior relative to $H_c$.
Since $K_0$ is compact and $a_i<c(p)<b_i$ for every $p\in K_0$, there exists $\delta_1>0$ such that $a_i+\delta_1<c(p)<b_i-\delta_1$ for every $p\in K_0$.
On the compact set $K_0\times[-\delta_1,\delta_1]$, the continuous function $(p,u)\mapsto h_i^{-1}(c(p)+u,p)$ takes values in $(a'_i,b'_i)$ and equals $c'(p)$ at $u=0$.
By uniform continuity, there exists $0<\delta\leq\delta_1$ such that, for every $p\in K_0$ and every $u\in(-\delta,\delta)$, one has $\abs{h_i^{-1}(c(p)+u,p)-c'(p)}<\delta'$ and $a_i+\delta<c(p)<b_i-\delta$.
Since $h^{-1}$ acts separately in each coordinate, $H^{-1}$ carries every normal segment $\{(y+ue_i,t,p):\abs{u}<\delta\}$ with $(y,p)\in h(\widehat S')$ and $t\in\DSt{k}$ into the normal segment $\{(x+u'e_i,t,p):\abs{u'}<\delta'\}$ at $(x,p)=h^{-1}(y,p)\in\widehat S'$.
The latter lies in a single stratum of $H^*E$ (\lk{section*.1831}{\textup{{\textup  {(i)}}\null }}), so applying $H$ places the former in a single stratum of $E$ (\lk{definition.13.2.9}{Definition\nobreakspace 13.2.9\null }).
By~\lk{section*.1831}{\textup{{\textup  {(i)}}\null }}, $h(S')$ is strong for $E$ over $K_0$.

\emph{Assertion~\lk{section*.1833}{\textup{{\textup  {(iii)}}\null }}.}
The gluing does not depend on the collar widths (\lk{section*.1653}{Lemma\nobreakspace 14.3.6\null \nobreakspace\textup{{\textup  {(iii)}}\null }}), so we may choose its half-width $\eta>0$ smaller than the width of the strong separator and smaller than $\min\{c-u_i,v_i-c\}$.
By~\lk{section*.1831}{\textup{{\textup  {(i)}}\null }}, every normal segment $\{(x+ue_i,t,p):\abs{u}<\eta\}$ with $(x,t,p)\in(Q\cap\{x_i=c\})\times\DSt{k}\times K$ lies in a single stratum of $E$ and in one open face of $Q$, hence in a single stratum of $E\|_Q$.
Every stratum of $E\|_{Q^-}$ or $E\|_{Q^+}$ also lies in a single stratum of $E\|_Q$ (\lk{section*.1381}{Lemma\nobreakspace 13.3.3\null \nobreakspace\textup{{\textup  {(i)}}\null }}), and for each stratum $S$ of the common collar profile $F_0=E\|_{Q\cap\{x_i=c\}}$, the connected product $S\times(c-\eta,c+\eta)_i$ lies in a single stratum of $E\|_Q$.
Thus every stratum $A$ of $E\|_Q$ is a union of equivalence classes of \lk{section*.1650}{Construction\nobreakspace 14.3.5\null \nobreakspace\textup{{\textup  {(2)}}\null }}.
On the open subsets $\{x_i<c\}$, $\{x_i>c\}$, and $\{\abs{x_i-c}<\eta\}$ of $Q\times\DSt{k}\times K$, the intersections of $A$ are partitioned into their connected components by the strata of $E\|_{Q^-}$, the strata of $E\|_{Q^+}$, and the products $S\times(c-\eta,c+\eta)_i$ ($S\in F_0$), respectively.
Since $E\|_{Q^-}$ and $E\|_{Q^+}$ are normal families, they are locally finite partitions (\lk{definition.13.8.7}{Definition\nobreakspace 13.8.7\null }), and the strata of $F_0$ are the strata of $E\|_{Q^-}$ contained in $\{x_i=c\}$ (\lk{definition.13.8.6}{Definition\nobreakspace 13.8.6\null }), so $\{S\times(c-\eta,c+\eta)_i:S\in F_0\}$ is also locally finite on $\{\abs{x_i-c}<\eta\}$.
In each of the three open subsets of $A$, every connected component is closed in that subset, and every point of a component has a neighbourhood in that subset meeting only finitely many other components, whose union is closed and disjoint from the point; hence every component is open in $A$.
For every point $(x,t,p)$ of an equivalence class $C\subseteq A$ of \lk{section*.1650}{Construction\nobreakspace 14.3.5\null \nobreakspace\textup{{\textup  {(2)}}\null }}, the class $C$ contains the stratum of $E\|_{Q^-}$ through $(x,t,p)$ when $x_i<c$, the stratum of $E\|_{Q^+}$ through $(x,t,p)$ when $x_i>c$, and the product $S\times(c-\eta,c+\eta)_i$ ($S\in F_0$) through $(x,t,p)$ when $x_i=c$.
Hence every equivalence class $C\subseteq A$ is a union of open subsets of $A$, so $C$ is open in $A$.
As $A$ is connected, $A$ is a single class.
\end{proof}

\begin{lemma}[Strong partitions under coarsening and base change]
\label{lem:arrgen-strong-partitions}
Let $E\in\Norm^{\geq r}_{n,k}(K)$ on $D$ be as in \lk{hypothesis.14.8.12}{Hypothesis\nobreakspace 14.8.12\null }, let $K_0\subseteq K$, and let $P$ be a slicing partition of $D$.
\begin{enumerate}[label=\textup{(\roman*)}]
  \item\ilb{item:arrgen-strong-partitions-carriers}
    The partition $P$ is strong for $E$ over $K$ if and only if the tuple-cell atlas $\cA(P,\Rect(P))$ (\lk{construction.14.8.9}{Construction\nobreakspace 14.8.9\null }) is a strong carrier system for $E$ over $K$ (\lk{definition.14.8.15}{Definition\nobreakspace 14.8.15\null }).
    In this case $E\|_Q\in\Norm^{\geq r_J}_{n-\abs{J},k}(K)$ for every $Q\in\cA(P,\Rect(P))$ fixing coordinate set $J$.
  \item\ilb{item:arrgen-strong-partitions-coarsening}
    If $P$ is strong for $E$ over $K$ and $P'\preceq P$, then every separator of every binary slicing tree presenting $P'$ is strong for $E$ over $K$.
  \item\ilb{item:arrgen-strong-partitions-base-change}
    Let $g\colon\DSt{\ell}\times K'\to\DSt{k}\times K$ be a row-preserving PL map, and let $K_0'\subseteq K'$ satisfy $g(\DSt{\ell}\times K_0')\subseteq\DSt{k}\times K_0$.
    Every fixed strong separator for $E$ over $K_0$ is one for $g^*E$ over $K_0'$, and every slicing partition that is strong for $E$ over $K_0$ is strong for $g^*E$ over $K_0'$.
  \item\ilb{item:arrgen-strong-partitions-transverse}
    If every separator of a binary slicing tree $T$ on $D$ is a fixed strong separator for $E$ over $K_0$, then $T$ is transverse for $(e_0^*E)_p$ for every $p\in K_0$ (\lk{section*.1763}{Definition\nobreakspace 14.7.5\null \nobreakspace\textup{{\textup  {(1)}}\null }}).
\end{enumerate}
\end{lemma}
\begin{proof}[prf:arrgen-strong-partitions]
Let $P$ be strong for $E$ over $K$.
The atlas $\cA(P,\Rect(P))$ is closed under coordinate faces and nonempty intersections (\lk{construction.14.8.9}{Construction\nobreakspace 14.8.9\null }), so \lk{section*.1828}{Lemma\nobreakspace 14.8.17\null \nobreakspace\textup{{\textup  {(i)}}\null }}, applied to $P$ alone, shows that it is a strong carrier system.
The restrictions $E\|_Q$ are normal by \lk{section*.1829}{Lemma\nobreakspace 14.8.17\null \nobreakspace\textup{{\textup  {(ii)}}\null }}.

Conversely, let $\cA(P,\Rect(P))$ be a strong carrier system for $E$ over $K$, let $P'\preceq P$, and let $(Q,i,c)$ be an internal node of a tree presenting $P'$.
The child $Q^-=Q\cap\{x_i\leq c\}$ is a union of leaves in $P'$, so $Q^-\in\Rect(P')\subseteq\Rect(P)\subseteq\cA(P,\Rect(P))$ (\lk{section*.1735}{Lemma\nobreakspace 14.6.6\null \nobreakspace\textup{{\textup  {(iii)}}\null }}).
Its facet $F=Q\cap\{x_i=c\}$ satisfies $a_i<c<b_i$.
By \lk{section*.1824}{Definition\nobreakspace 14.8.15\null \nobreakspace\textup{{\textup  {(2)}}\null }}, $F$ is contained in a fixed strong separator for $E$ over $K$ in coordinate $i$ at level $c$.
Its enlargement and width also show that $F$ is strong.
This proves~\lk{section*.1836}{\textup{{\textup  {(ii)}}\null }}, and the case $P'=P$ completes~\lk{section*.1835}{\textup{{\textup  {(i)}}\null }}.

For~\lk{section*.1837}{\textup{{\textup  {(iii)}}\null }}, if $K_0=\varnothing$, then $\DSt{\ell}\neq\varnothing$ and $g(\DSt{\ell}\times K_0')\subseteq\DSt{k}\times\varnothing$ force $K_0'=\varnothing$, so every constant separator is vacuously a fixed strong separator for $g^*E$ over $K_0'$ (\lk{definition.14.8.14}{Definition\nobreakspace 14.8.14\null }), and both claims hold.
Assume now that $K_0\neq\varnothing$, and let $S$ be a fixed strong separator for $E$ over $K_0$ in coordinate $1\leq i\leq n$ at level $c\in(a_i,b_i)$.
Let $\widehat S_0\times K_0$ be a constant enlargement of $S$ for $E$ over $K_0$ with width $\delta>0$ (\lk{definition.14.8.14}{Definition\nobreakspace 14.8.14\null }), where $\widehat S_0\subseteq D\cap\{x_i=c\}$ is a closed coordinate rectangle.
Since $K_0\neq\varnothing$, we have $a_i+\delta<c<b_i-\delta$ and $\widehat S_0$ contains $S$ in its interior relative to $D\cap\{x_i=c\}$, so $\widehat S_0\times K_0'$ contains $S\times K_0'$ in its interior relative to $(D\cap\{x_i=c\})\times K_0'$.
Put $\widehat S_\ell'=\widehat S_0\times\DSt{\ell}\times K_0'$.
For every $(x,t',p')\in\widehat S_\ell'$, write $(t,p)=g(t',p')\in\DSt{k}\times K_0$; the map $\id_D\times g$ carries the segment $\{(x+ue_i,t',p'):\abs{u}<\delta\}\subseteq D\times\DSt{\ell}\times K_0'$ to $\{(x+ue_i,t,p):\abs{u}<\delta\}$, which lies in a single stratum of $E^{\mathrm{unm}}$ (\lk{definition.14.8.14}{Definition\nobreakspace 14.8.14\null }).
Since $(g^*E)^{\mathrm{unm}}=g^*(E^{\mathrm{unm}})$ over $D$ (\lk{section*.1821}{Lemma\nobreakspace 14.8.13\null \nobreakspace\textup{{\textup  {(iv)}}\null }}) and $(-\delta,\delta)$ is connected, the segment $\{(x+ue_i,t',p'):\abs{u}<\delta\}$ lies in a single stratum of $(g^*E)^{\mathrm{unm}}|_{D\times\DSt{\ell}\times K'}$ (\lk{definition.13.2.9}{Definition\nobreakspace 13.2.9\null }, \lk{section*.1381}{Lemma\nobreakspace 13.3.3\null \nobreakspace\textup{{\textup  {(i)}}\null }}).
Hence, for every stratum $A'$ of $(g^*E)^{\mathrm{unm}}|_{D\times\DSt{\ell}\times K'}$, its preimage in $\widehat S_\ell'\times(-\delta,\delta)_i$ under $(x,t',p',u)\mapsto(x+ue_i,t',p')$ equals $(A'\cap\widehat S_\ell')\times(-\delta,\delta)$, whose connected components are the products of those of $A'\cap\widehat S_\ell'$ with $(-\delta,\delta)$ (\lk{definition.13.2.9}{Definition\nobreakspace 13.2.9\null }, \lk{section*.1381}{Lemma\nobreakspace 13.3.3\null \nobreakspace\textup{{\textup  {(i)}}\null }}, \lk{notation.13.2.10}{Notation\nobreakspace 13.2.10\null }).
Thus $S$ is a fixed strong separator for $g^*E$ over $K_0'$ with constant enlargement $\widehat S_0\times K_0'$ and width $\delta$ (\lk{definition.14.8.14}{Definition\nobreakspace 14.8.14\null }).
Every slicing partition that is strong for $E$ over $K_0$ is therefore strong for $g^*E$ over $K_0'$ (\lk{definition.14.8.18}{Definition\nobreakspace 14.8.18\null }).

For~\lk{section*.1838}{\textup{{\textup  {(iv)}}\null }}, put $F=(e_0^*E)_p$.
By~\lk{section*.1837}{\textup{{\textup  {(iii)}}\null }}, the separators of $T$ are strong for $F$.
Let $(Q,i,c)$ be an internal node of $T$ such that the separators of all its ancestors are transverse for $F$, and let $x\in Q$ with $x_i=c$.
The stratum of $F^{\mathrm{unm}}$ through $x$ contains an open segment in the direction $e_i$.
If $b$ is its dimension, then $\last_b$ is locally injective on it (\lk{definition.13.4.5}{Definition\nobreakspace 13.4.5\null }), so $i\geq n-b+1$.
Hence $x\notin(F^{\mathrm{unm}})^{\leq n-i}\cap Q=Z_{n-i}(F\|_Q)$ (\lk{section*.1768}{Lemma\nobreakspace 14.7.9\null \nobreakspace\textup{{\textup  {(iii)}}\null }}), and the separator of $Q$ is transverse.
Induction down $T$ proves the claim.
\end{proof}

\begin{lemma}[Normal union of a grid family]
\label{lem:arrgen-grid-union}
Let $n\geq1$, $0\leq r\leq n$, $k\geq0$, let $\cG$ be a finite rectangular grid on a full-dimensional closed rectangle $D=\prod_{i=1}^n[a_i,b_i]$, and let $x\in\Grid^{\geq r}_k(\cG)_p$ (\lk{definition.14.3.12}{Definition\nobreakspace 14.3.12\null }).
Repeated normal facet gluing (\lk{section*.1650}{Construction\nobreakspace 14.3.5\null \nobreakspace\textup{{\textup  {(2)}}\null }}) of the top-dimensional cells of $x$ along the interior hyperplanes of $\cG$ gives a family $E_x\in\Norm^{\geq r}_{n,k,p}$ on $D$ that does not depend on the order of the gluings, and $E_{\beta^*x}=\beta^*E_x$ for every $\beta\colon[p']\to[p]$.

For a moving array $y\in\Mov^{\geq r}_{n,k}(m)_p$ with every $m_i\geq1$, let $E_y$ be the top-dimensional entry of its image under the spatial operators of the maps $[1]\to[m_i]$ with values $0$ and $m_i$ (\lk{section*.1677}{Construction\nobreakspace 14.4.4\null \nobreakspace\textup{{\textup  {(2)}}\null }}).
Then $\phi^*E_y=E_{\phi^*y}$ for every chart tuple $\phi$ of $y$ (\lk{definition.14.4.2}{Definition\nobreakspace 14.4.2\null }).
\end{lemma}
\begin{proof}[prf:arrgen-grid-union]
The collar profiles of a normal facet gluing are the glued collar profiles of its two sides (\lk{section*.1653}{Lemma\nobreakspace 14.3.6\null \nobreakspace\textup{{\textup  {(iii)}}\null }}), so every gluing produces normal families with the matching profiles required by the next one.
After rescaling $D$ to $[0,1]^n$, the cells of $x$ form a moving normal array with constant grid lists, with charts that interpolate affinely between consecutive integers (\lk{definition.14.4.2}{Definition\nobreakspace 14.4.2\null }).
Then $E_x$ is the top-dimensional entry of its image under the spatial operators of the maps $[1]\to[m_i]$ with values $0$ and $m_i$, because forgetting an interior face is the normal facet gluing along it.
These operators compose strictly and commute with one another and with external operators (\lk{lemma.14.4.5}{Lemma\nobreakspace 14.4.5\null }).
They are defined by unions and connected components, so they also commute with transport along a chart tuple, which gives $\phi^*E_y=E_{\phi^*y}$.
\end{proof}

\begin{lemma}[Grid families are normal families with strong grid hyperplanes]
\label{lem:arrgen-grid-restriction}
Let $n$, $r$, $k$, $\cG$, and $D$ be as in \lk{lemma.14.8.21}{Lemma\nobreakspace 14.8.21\null }, and write $P_{\cG}$ for the slicing partition of $D$ into the top-dimensional cells of $\cG$.
\begin{enumerate}[label=\textup{(\roman*)}]
  \item\ilb{item:arrgen-grid-restriction-union}
    For every $x=(x_I)_I\in\Grid^{\geq r}_k(\cG)_p$, the partition $P_{\cG}$ is strong for $E_x$ over $\Delta^p$ (\lk{definition.14.8.18}{Definition\nobreakspace 14.8.18\null }), and $E_x\|_I=x_I$ for every $I\in\operatorname{Box}(\cG)$.
  \item\ilb{item:arrgen-grid-restriction-inverse}
    For every $E\in\Norm^{\geq r}_{n,k,p}$ on $D$ for which $P_{\cG}$ is strong over $\Delta^p$, the restrictions $(E\|_I)_I$ form an element $x\in\Grid^{\geq r}_k(\cG)_p$ with $E_x=E$.
  \item\ilb{item:arrgen-grid-restriction-affine}
    For every affine map $f\colon\Delta^{p'}\to\Delta^p$ and every $x\in\Grid^{\geq r}_k(\cG)_p$, the pullbacks $f^*x=(f^*x_I)_I$ form an element of $\Grid^{\geq r}_k(\cG)_{p'}$ with $E_{f^*x}=f^*E_x$.
\end{enumerate}
\end{lemma}
\begin{proof}[prf:arrgen-grid-restriction]
\emph{Assertion~\lk{section*.1841}{\textup{{\textup  {(i)}}\null }}.}
Let $H=D\cap\{x_i=c\}$ be an interior hyperplane of $\cG$.
Glue first the cells on either side of $H$ and then along $H$ (\lk{lemma.14.8.21}{Lemma\nobreakspace 14.8.21\null }).
By \lk{section*.1653}{Lemma\nobreakspace 14.3.6\null \nobreakspace\textup{{\textup  {(iii)}}\null }}, $E_x$ is a product $F_0\times(c-\eta,c+\eta)_i$ near $H$, so $H$ is a fixed strong separator for $E_x$ with constant enlargement $H\times\Delta^p$ (\lk{section*.1831}{Lemma\nobreakspace 14.8.19\null \nobreakspace\textup{{\textup  {(i)}}\null }}).
Every separator contained in $H$ is strong with the same enlargement and width.
The partition $P_{\cG}$ is presented by the tree $T_{\cG}$ that cuts $D$ at the interior levels of $\cG$ in the first coordinate, then every piece at those in the second coordinate, and so on.
Its separators lie in the interior hyperplanes, so $P_{\cG}$ is strong for $E_x$.

In a single facet gluing $G=E^-\cup_iE^+$, the families $G$ and $E^\pm$ agree on the open side, and the restriction of $G$ to $D\cap\{x_i=c\}$ is the common profile of $E^-$ and $E^+$ (\lk{section*.1653}{Lemma\nobreakspace 14.3.6\null \nobreakspace\textup{{\textup  {(iii)}}\null }}).
Hence $G\|_{D^\pm}=E^\pm$.
Since $(E\|_B)\|_I=E\|_I$ for closed coordinate rectangles $I\subseteq B$ (\lk{section*.1381}{Lemma\nobreakspace 13.3.3\null \nobreakspace\textup{{\textup  {(i)}}\null }}), it follows by induction that $E_x\|_I=x_I$ for every top-dimensional cell $I$.
The other cells are faces of these, and their entries are the collar profiles, hence $E_x\|_I=x_I$ for every $I\in\operatorname{Box}(\cG)$.

\emph{Assertion~\lk{section*.1842}{\textup{{\textup  {(ii)}}\null }}.}
The cells of $\cG$ are the leaves of $T_{\cG}$ and their coordinate faces, so they belong to $\cA(P_{\cG},\Rect(P_{\cG}))$, and $E\|_I\in\Norm^{\geq r_{J(I)}}_{n-\abs{J(I)},k,p}$ by \lk{section*.1835}{Lemma\nobreakspace 14.8.20\null \nobreakspace\textup{{\textup  {(i)}}\null }}.
Restriction in stages shows that these families have matching profiles, so they form an element $x\in\Grid^{\geq r}_k(\cG)_p$.

By \lk{section*.1836}{Lemma\nobreakspace 14.8.20\null \nobreakspace\textup{{\textup  {(ii)}}\null }} and \lk{section*.1833}{Lemma\nobreakspace 14.8.19\null \nobreakspace\textup{{\textup  {(iii)}}\null }}, $E\|_Q$ is the normal facet gluing of $E\|_{Q^-}$ and $E\|_{Q^+}$ for every internal node $Q$ of $T_{\cG}$.
Induction up $T_{\cG}$ gives $E_x=E$.

\emph{Assertion~\lk{section*.1843}{\textup{{\textup  {(iii)}}\null }}.}
The map $\id_{\DSt{k}}\times f$ is row-preserving, so the $f^*x_I$ are normal with matching profiles (\lk{section*.1553}{Theorem\nobreakspace 13.9.1\null \nobreakspace\textup{{\textup  {(iv)}}\null }}), and $P_{\cG}$ is strong for $f^*E_x$ (\lk{section*.1837}{Lemma\nobreakspace 14.8.20\null \nobreakspace\textup{{\textup  {(iii)}}\null }}).
Since $(f^*E_x)\|_I=f^*(E_x\|_I)=f^*x_I$, assertion~\lk{section*.1842}{\textup{{\textup  {(ii)}}\null }} gives $E_{f^*x}=f^*E_x$.
\end{proof}

\begin{definition}[Complete transverse and strong slicing resolutions]
\label{def:arrgen-cut-resolutions}
Fix $n\geq1$, $0\leq r\leq n$, $k\geq0$, and a finite rectangular grid $\cG$ on a full-dimensional closed rectangle $D=\prod_{i=1}^n[a_i,b_i]$ (with base $\Grid^{\geq r}_k(\cG)$ as in \lk{definition.14.3.12}{Definition\nobreakspace 14.3.12\null }).
For each $x\in\Grid^{\geq r}_k(\cG)_p$, write $E_x\in\Norm^{\geq r}_{n,k,p}$ on $D$ for the normal union of its top-dimensional grid cells (\lk{lemma.14.8.21}{Lemma\nobreakspace 14.8.21\null }).
\begin{enumerate}[label=\textup{(\arabic*)}]
  \item\ilb{item:arrgen-cut-resolutions-transverse}
    Let $\ResOp^{\mathrm{tr},\geq r}_{\cG,k;\bullet,\bullet}$ be the bisimplicial set whose $(p,q)$-simplices are pairs $(x,P_0\preceq\cdots\preceq P_q)$ with $x\in\Grid^{\geq r}_k(\cG)_p$ and constant-level slicing partitions $P_0\preceq\cdots\preceq P_q$ of $D$ refining $\cG$ such that $P_j\in\Cut^{\mathrm{tr}}((e_0^*E_x)_u)$ for every $0\leq j\leq q$ and every $u\in\Delta^p$ (\lk{definition.14.8.1}{Definition\nobreakspace 14.8.1\null }).
    External operators pull back $x$, and refinement operators delete or repeat partitions in the chain.
  \item\ilb{item:arrgen-cut-resolutions-strong}
    Let $\ResOp^{\mathrm{str},\geq r}_{\cG,k;\bullet,\bullet}\subseteq\ResOp^{\mathrm{tr},\geq r}_{\cG,k;\bullet,\bullet}$ be the sub-bisimplicial set consisting of the pairs $(x,P_0\preceq\cdots\preceq P_q)$ for which $P_q$ is strong for $E_x$ over $\Delta^p$ (\lk{definition.14.8.18}{Definition\nobreakspace 14.8.18\null }, \lk{lemma.14.8.20}{Lemma\nobreakspace 14.8.20\null }).
  \item\ilb{item:arrgen-cut-resolutions-realizations}
    Write $\ResOp^{\mathrm{tr},\geq r}_{\cG,k}=\abs{\diag\ResOp^{\mathrm{tr},\geq r}_{\cG,k;\bullet,\bullet}}$ and $\ResOp^{\mathrm{str},\geq r}_{\cG,k}=\abs{\diag\ResOp^{\mathrm{str},\geq r}_{\cG,k;\bullet,\bullet}}$, with inclusion $\iota_{\cG,k}$ and augmentations fitting into the commutative triangle
    \[
      \dg{157}{157.03375pt}{32.60408pt}{32.60408pt}
    \]
    When $\cG$ is the trivial one-cell grid on $D^n$, for which $\Grid^{\geq r}_k(\cG)=\Norm^{\geq r}_{n,k}$, write $\ResOp^{\mathrm{tr},\geq r}_{n,k;\bullet,\bullet}$, $\ResOp^{\mathrm{str},\geq r}_{n,k;\bullet,\bullet}$, $\ResOp^{\mathrm{tr},\geq r}_{n,k}$, $\ResOp^{\mathrm{str},\geq r}_{n,k}$, $\iota_k$, $\varepsilon_k$, and $\varepsilon_k^{\mathrm{str}}$.
\end{enumerate}
\end{definition}

By \lk{lemma.14.8.20}{Lemma\nobreakspace 14.8.20\null }, every partition $P_j$ of a strong chain is strong for $E_x$, and $E_x$ restricts to a normal family on every member of the tuple-cell atlas $\cA(P_q,\Rect(P_q))$, in particular on all cells and faces of $\cG$.

\begin{definition}[Endpoint-closed families of separators]
\label{def:arrgen-endpoint-closed}
Let $n\geq1$, let $D=\prod_{i=1}^n[a_i,b_i]\subset\R^n$ be a full-dimensional closed rectangle, and let $\Gamma$ be a finite simplicial complex.
Suppose given finitely many families indexed by $\alpha$, each assigned compact subpolyhedra $L_\alpha\subseteq\operatorname{int}_{\abs{\Gamma}}K_\alpha\subseteq K_\alpha\subseteq\abs{\Gamma}$ and a PL cutoff $\theta_\alpha\colon\abs{\Gamma}\to[0,1]$ equal to $1$ on $L_\alpha$ with $\supp(\theta_\alpha)\subseteq\operatorname{int}_{\abs{\Gamma}}K_\alpha$.
Suppose further that each family $\alpha$ carries a finite list of partial separators $S_v=Q_v\cap\{x_{i_v}=c_v\}$ ($v\in\{1,\ldots,N\}$, belonging to family $\alpha(v)$), where $Q_v=\prod_{j=1}^n[\ell_{v,j},h_{v,j}]\subseteq D$ satisfies $\ell_{v,j}<h_{v,j}$, $a_{i_v}<c_v<b_{i_v}$, and $c_v\in[\ell_{v,i_v},h_{v,i_v}]$.
A family $\alpha$ is \emph{endpoint-closed} if, whenever $v$ has $\alpha(v)=\alpha$, $j\neq i_v$, and an endpoint $e\in\{\ell_{v,j},h_{v,j}\}$ lies strictly inside $(a_j,b_j)$, there exists $w\in\{1,\ldots,N\}$ with $\alpha(w)=\alpha$, $i_w=j$, $c_w=e$, and $Q_v\subseteq Q_w$.
\end{definition}

\begin{lemma}[Tree separators and box faces are endpoint-closed]
\label{lem:arrgen-endpoint-closed-examples}
Let $D=\prod_{i=1}^n[a_i,b_i]\subset\R^n$ be a full-dimensional closed rectangle.
\begin{enumerate}[label=\textup{(\roman*)}]
  \item\ilb{item:arrgen-endpoint-closed-examples-tree}
    The internal separators of every binary slicing tree $T$ on $D$ (\lk{section*.1731}{Definition\nobreakspace 14.6.2\null \nobreakspace\textup{{\textup  {(1)}}\null }}) form an endpoint-closed family (\lk{definition.14.8.24}{Definition\nobreakspace 14.8.24\null }).
  \item\ilb{item:arrgen-endpoint-closed-examples-box}
    For every full-dimensional closed box $B\subseteq\operatorname{int}(D)$, the $2n$ codimension-$1$ faces of $B$ (each taken with $Q_v=B$) form an endpoint-closed family.
\end{enumerate}
\end{lemma}
\begin{proof}[prf:arrgen-endpoint-closed-examples]
In~\lk{section*.1848}{\textup{{\textup  {(i)}}\null }}, every endpoint $e\in(a_j,b_j)$ of a node $Q_v$ of $T$ is introduced as the level $c_w$ of an ancestor internal node $(Q_w,j,c_w)$ of $T$, which satisfies $Q_v\subseteq Q_w$.
In~\lk{section*.1849}{\textup{{\textup  {(ii)}}\null }}, every face endpoint $e\in(a_j,b_j)$ of $B$ is the level of one of the two $x_j$-faces of $B$, with $Q_v=B=Q_w$.
\end{proof}

\begin{construction}[Slab compression along endpoint-closed separators]
\label{con:arrgen-band-compression}
Let $D=\prod_{i=1}^n[a_i,b_i]$, $\Gamma$, $(L_\alpha,K_\alpha,\theta_\alpha)$, and the endpoint-closed separator families $\{S_v\}_{v=1}^N$ be as in \lk{definition.14.8.24}{Definition\nobreakspace 14.8.24\null }.
For each $1\leq i\leq n$, let $V_i\subset[a_i,b_i]$ be a finite set containing $a_i$, $b_i$, all endpoints $\ell_{v,i},h_{v,i}$, all levels $c_v$ with $i_v=i$, and all additional specified listed levels, and let $g>0$ be the minimal gap between distinct elements of $V_i$ across all $1\leq i\leq n$.
Call a closed coordinate rectangle $Q=\prod_{j=1}^n[u_j,v_j]\subseteq D$, with $a_j\leq u_j\leq v_j\leq b_j$, a \emph{listed-endpoint coordinate rectangle} if $u_j,v_j\in V_j$ for every $1\leq j\leq n$.
Fix parameters $0<\delta<g/8$ and $0<2\varepsilon<\delta/8$.
For $0\leq\eta\leq\delta$ and $1\leq v\leq N$, put
\[
  S_v^{[\eta]}=\Bigl([c_v-\eta,c_v+\eta]_{i_v}\times\prod_{j\neq i_v}[\ell_{v,j}-\eta,h_{v,j}+\eta]\Bigr)\cap D.
\]
For each $1\leq v\leq N$ and $j\neq i_v$, define the PL cutoff $\kappa_{v,j}\colon[a_j,b_j]\to[0,2\varepsilon]$ to equal $2\varepsilon$ when $\operatorname{dist}(x_j,[\ell_{v,j},h_{v,j}])\leq\delta/4$, $0$ when $\operatorname{dist}(x_j,[\ell_{v,j},h_{v,j}])\geq\delta/2$, and affine in distance on $[\delta/4,\delta/2]$.
For every $s\in[0,1]$, set
\begin{equations*}[rL]
  b_{v,s}(x,p)&=\min\bigl\{s\varepsilon,\,\varepsilon\theta_{\alpha(v)}(p),\,(2\varepsilon-\abs{x_{i_v}-c_v})_+,\,\kappa_{v,j}(x_j):j\neq i_v\bigr\},\\
  F_{v,s}(x,p)_{i_v}&=c_v+\bigl((x_{i_v}-c_v)-b_{v,s}(x,p)\bigr)_+-\bigl(-(x_{i_v}-c_v)-b_{v,s}(x,p)\bigr)_+,
\end{equations*}
with $F_{v,s}(x,p)_j=x_j$ for $j\neq i_v$.
Form the composite
\[
  G_s\colon D\times\abs{\Gamma}\to D,
  \qquad
  G_s(x,p)=\bigl(F_{N,s}(-,p)\circ\cdots\circ F_{1,s}(-,p)\bigr)(x),
\]
in one fixed global order, writing $x^{(0)}=x$, $x^{(m)}=F_{m,s}(x^{(m-1)},p)$ ($1\leq m\leq N$), and $x^{(N)}=G_s(x,p)$.
\end{construction}

\begin{lemma}[Invariants of slab compression]
\label{lem:arrgen-band-compression}
Under the setup of \lk{construction.14.8.26}{Construction\nobreakspace 14.8.26\null }, the composite PL map $G_s\colon D\times\abs{\Gamma}\to D$ ($s\in[0,1]$) satisfies:
\begin{enumerate}[label=\textup{(\roman*)}]
  \item\ilb{item:arrgen-band-compression-invariant-rectangles-local-dependence}
    Every $F_{v,s}$ (and every prefix or suffix composite) maps into itself every listed-endpoint coordinate rectangle $Q\subseteq D$ (singletons included) and every enlargement $Q^{[\eta]}=\prod_{j=1}^n[\min_j Q-\eta,\max_j Q+\eta]\cap D$ ($0\leq\eta\leq\delta$), and every iterate satisfies $\abs{x_j^{(m)}-x_j}<2\varepsilon<\delta/8$.
  \item\ilb{item:arrgen-band-compression-local-dependence}
    For every $(x,p,s)\in D\times\abs{\Gamma}\times[0,1]$, there exists a coordinate subset $I\subseteq\{1,\ldots,n\}$ with the following two properties.
    \begin{enumerate}[label=\textup{(\alph*)}]
      \item For all $(y,q,u)$ in an open neighbourhood of $(x,p,s)$, $G_u(y,q)_j=y_j$ for every $j\notin I$, and $G_u(y,q)_j$ depends only on $(y_I,q,u)$ for every $j\in I$.
      \item If $I\neq\varnothing$, then there exists $w\in\{1,\ldots,N\}$ with $i_w=\min I$, $p\in K_{\alpha(w)}$, and $G_s(x,p)\in S_w^{[\delta]}$.
    \end{enumerate}
  \item\ilb{item:arrgen-band-compression-tail-containment}
    Let $(E_\sigma)_{\sigma\in\Gamma}$ be a face-compatible collection in $\Norm^{\geq r}_{n,k}(\sigma)$ on $D$ such that each $S_v^{[\delta]}$ avoids $Z_{n-i_v}^{\mathrm{rel}}(E_\sigma^{\mathrm{unm}})$ over $K_{\alpha(v)}\cap\sigma$ (\lk{construction.14.3.7}{Construction\nobreakspace 14.3.7\null }, \lk{notation.14.7.4}{Notation\nobreakspace 14.7.4\null }).
    Then at every $(x,t,p,s)\in D\times\DSt{k}\times\sigma\times[0,1]$, if the stratum of $E_\sigma^{\mathrm{unm}}$ through $(G_s(x,p),t,p)$ has relative spatial dimension $b$, the dependency subset $I$ of~\lk{section*.1852}{\textup{{\textup  {(ii)}}\null }} satisfies $I\subseteq\{n-b+1,\ldots,n\}$.
  \item\ilb{item:arrgen-band-compression-distant-locus-exterior-collars-strong-separators}
    If $\operatorname{dist}_\infty(x,S_v)>\delta/2$ for every $v$ with $p\in\supp(\theta_{\alpha(v)})$, then $G_u(y,q)=y$ for all $(y,q,u)$ near $(x,p,s)$.
    In particular, this holds wherever $\operatorname{dist}_\infty(x,\bigcup_v S_v)>\delta$.

    Let $0<\delta_E<1$, put $h_j=(b_j-a_j)/2$, and put
    \[
      \delta_0=\min\Bigl\{\delta_E,\frac{g}{4\max_jh_j}\Bigr\}.
    \]
    On every exterior collar $W_J^\eta(\delta_0)$ of $D$ (\lk{convention.14.3.3}{Convention\nobreakspace 14.3.3\null }, \lk{notation.13.8.1}{Notation\nobreakspace 13.8.1\null }), $G_s$ fixes $x_J$, and its remaining coordinates are independent of $x_J$.

    For every $1\leq i\leq n$, $c\in V_i$ and $0<\lambda<\delta/4$, the iterates of a point with $\abs{x_i-c}\leq\lambda$ satisfy $\abs{x_i^{(m)}-c}\leq\lambda$, and their coordinates $x_j^{(m)}$ with $j\neq i$ are independent of $x_i$ on $\{x\in D:\abs{x_i-c}\leq\lambda\}$.
  \item\ilb{item:arrgen-band-compression-final-endpoint}
    For every $v\in\{1,\ldots,N\}$ and every $p\in L_{\alpha(v)}$, on the set
    \[
      \bigl\{x\in D:\abs{x_{i_v}-c_v}\leq\varepsilon,\ \operatorname{dist}(x_j,[\ell_{v,j},h_{v,j}])\leq\delta/8\text{ for }j\neq i_v\bigr\}
    \]
    we have $G_1(x,p)_{i_v}=c_v$, and $G_1(x,p)_j$ ($j\neq i_v$) is independent of $x_{i_v}$.
\end{enumerate}
\end{lemma}
\begin{proof}[prf:arrgen-band-compression]
\emph{Assertion~\lk{section*.1851}{\textup{{\textup  {(i)}}\null }}.}
Each $F_{v,s}$ alters only coordinate $i_v$, moves $x_{i_v}$ inside the closed segment between $x_{i_v}$ and $c_v$, and equals $\id$ whenever $\abs{x_{i_v}-c_v}\geq2\varepsilon$, hence in particular whenever $\abs{x_{i_v}-c_v}\geq\delta$.
For a listed-endpoint rectangle $Q$ and $0\leq\eta\leq\delta$, if $c_v\in[\min_{i_v}Q,\max_{i_v}Q]$ then $Q^{[\eta]}$ contains the segment from each of its points to $c_v$, whereas otherwise $c_v$ has distance at least $g-\eta>\delta$ from $Q^{[\eta]}$ and $F_{v,s}=\id$; thus $F_{v,s}(Q^{[\eta]})\subseteq Q^{[\eta]}$.
Along every orbit, if $\abs{x_j-c}<2\varepsilon$ for some $c\in V_j$, then $c$ is unique (since $g>8\delta>64\varepsilon$) and every iterate stays in the closed segment between $x_j$ and $c$, so $\abs{x_j^{(m)}-x_j}<2\varepsilon<\delta/8$.
If no such $c$ exists, then $x_j^{(m)}=x_j$ for every $m$.

\emph{Assertion~\lk{section*.1852}{\textup{{\textup  {(ii)}}\null }}.}
Put
\[
  A_v=\bigl\{(y,q,s):q\in\supp(\theta_{\alpha(v)}),\ \abs{y_{i_v}-c_v}\leq2\varepsilon,\ \operatorname{dist}(y_j,[\ell_{v,j},h_{v,j}])\leq\delta/2\text{ for }j\neq i_v\bigr\},
\]
set $V_{\mathrm{act}}=\{v:(x^{(v-1)},p,s)\in A_v\}$, and define
\[
  I=\bigcup_{v\in V_{\mathrm{act}}}\Bigl(\{i_v\}\cup\bigl\{j\neq i_v:\delta/4\leq\operatorname{dist}(x_j^{(v-1)},[\ell_{v,j},h_{v,j}])\leq\delta/2\bigr\}\Bigr).
\]
Outside $A_v$ we have $F_{v,s}=\id$ on an open neighbourhood, and for $v\in V_{\mathrm{act}}$ and $j\notin I$ we have $j\neq i_v$ and $\operatorname{dist}(x_j^{(v-1)},[\ell_{v,j},h_{v,j}])<\delta/4$, where $\kappa_{v,j}\equiv2\varepsilon$ is constant.
Inducting on $m=0,\ldots,N$ shows that near $(x,p,s)$, $x_j^{(m)}=y_j$ for $j\notin I$ and $x_j^{(m)}$ depends only on $(y_I,q,s)$ for $j\in I$.
If $I\neq\varnothing$ and $k_0=\min I$, choose $v\in V_{\mathrm{act}}$ witnessing $k_0\in I$; then $p\in\supp(\theta_{\alpha(v)})\subseteq K_{\alpha(v)}$ and $x^{(v-1)}\in S_v^{[\delta/2]}$.
If $k_0=i_v$, set $w=v$.
If $k_0\neq i_v$, then $\delta/4\leq\operatorname{dist}(x_{k_0}^{(v-1)},[\ell_{v,k_0},h_{v,k_0}])\leq\delta/2$, so the closer endpoint of $[\ell_{v,k_0},h_{v,k_0}]$ lies in $(a_{k_0},b_{k_0})$; by endpoint-closure (\lk{definition.14.8.24}{Definition\nobreakspace 14.8.24\null }), it equals $c_w$ for some $w$ with $\alpha(w)=\alpha(v)$, $i_w=k_0$, and $Q_v\subseteq Q_w$, again placing $x^{(v-1)}\in S_w^{[\delta/2]}\subseteq S_w^{[\delta]}$.
Invariance of $S_w^{[\delta]}$ under the suffix $F_{N,s}\circ\cdots\circ F_{v,s}$ (\lk{section*.1851}{\textup{{\textup  {(i)}}\null }}) yields $G_s(x,p)=x^{(N)}\in S_w^{[\delta]}$ over $p\in K_{\alpha(w)}$.

\emph{Assertion~\lk{section*.1853}{\textup{{\textup  {(iii)}}\null }}.}
If $I=\varnothing$, the inclusion is trivial.
If $I\neq\varnothing$ with $k_0=\min I$, then~\lk{section*.1852}{\textup{{\textup  {(ii)}}\null }} yields $w$ with $i_w=k_0$, $p\in K_{\alpha(w)}\cap\sigma$, and $G_s(x,p)\in S_w^{[\delta]}$.
Since $S_w^{[\delta]}$ avoids $Z_{n-k_0}^{\mathrm{rel}}(E_\sigma^{\mathrm{unm}})$ over $K_{\alpha(w)}\cap\sigma$, the stratum of $E_\sigma^{\mathrm{unm}}$ at $(G_s(x,p),t,p)$ has relative spatial dimension $b\geq n-k_0+1$, so $I\subseteq\{k_0,\ldots,n\}\subseteq\{n-b+1,\ldots,n\}$.

\emph{Assertion~\lk{section*.1854}{\textup{{\textup  {(iv)}}\null }}.}
If $\operatorname{dist}_\infty(x,S_v)>\delta/2$ for every $v$ with $p\in\supp(\theta_{\alpha(v)})$, induction on $m$ gives $x^{(m)}=x$ and $V_{\mathrm{act}}=\varnothing$, hence $I=\varnothing$.

Let $x\in W_J^\eta(\delta_0)$.
For every $j\in J$, the distance of $x_j$ to the corresponding endpoint $e_j\in\{a_j,b_j\}$ is less than $h_j\delta_0\leq g/4$.
If $i_v\in J$, then $\abs{x_{i_v}-c_v}\geq\frac34g>2\varepsilon$ because $c_v\in V_{i_v}$ is interior, so $F_{v,s}$ is the identity on the collar.
If $i_v\notin J$, then $F_{v,s}$ fixes $x_J$.
For $j\in J$, the interval $[\ell_{v,j},h_{v,j}]$ of length at least $g$ either contains $e_j$, hence $x_j$, so that $\kappa_{v,j}=2\varepsilon$ on the collar, or it has distance at least $\frac34g>\delta/2$ from $x_j$, so that $\kappa_{v,j}=0$.
The remaining coordinates of $F_{v,s}$ are therefore independent of $x_J$, and the claim for $G_s$ follows by composition.

Let $c\in V_i$ and $0<\lambda<\delta/4$.
The set $\{x\in D:\abs{x_i-c}\leq\lambda\}$ is an enlargement of the listed rectangle $D\cap\{x_i=c\}$, so~\lk{section*.1851}{\textup{{\textup  {(i)}}\null }} gives $\abs{x_i^{(m)}-c}\leq\lambda$ for every $m$.
If $i_v=i$, then $F_{v,s}$ fixes all coordinates $j\neq i$.
If $i_v\neq i$, then $\kappa_{v,i}$ is constant on $\{\abs{x_i-c}\leq\lambda\}$: its argument has distance at most $\lambda<\delta/4$ from $[\ell_{v,i},h_{v,i}]$ if $c\in[\ell_{v,i},h_{v,i}]$, and at least $g-\lambda>\delta/2$ otherwise.
In both cases the coordinates $j\neq i$ of $F_{v,s}$ are independent of the $i$th coordinate of its argument, and the claim follows by induction on $m$.

\emph{Assertion~\lk{section*.1855}{\textup{{\textup  {(v)}}\null }}.}
Take $p\in L_{\alpha(v)}$ and $x$ with $\abs{x_{i_v}-c_v}\leq\varepsilon$ and $\operatorname{dist}(x_j,[\ell_{v,j},h_{v,j}])\leq\delta/8$ ($j\neq i_v$).
By~\lk{section*.1854}{\textup{{\textup  {(iv)}}\null }} with $i=i_v$, $c=c_v$ and $\lambda=\varepsilon$, we have $\abs{x_{i_v}^{(m)}-c_v}\leq\varepsilon$ for every $m$, and $x_j^{(m)}$ ($j\neq i_v$) is independent of $x_{i_v}$.
By~\lk{section*.1851}{\textup{{\textup  {(i)}}\null }}, $\operatorname{dist}(x_j^{(v-1)},[\ell_{v,j},h_{v,j}])\leq\delta/8+2\varepsilon<\delta/4$ for $j\neq i_v$.
At step $v$ with $s=1$ and $\theta_{\alpha(v)}(p)=1$, this gives $b_{v,1}(x^{(v-1)},p)=\varepsilon\geq\abs{x_{i_v}^{(v-1)}-c_v}$ and hence $x_{i_v}^{(v)}=c_v$, which every subsequent step fixes.
\end{proof}

\begin{lemma}[Pullback of a normal family along slab compression]
\label{lem:arrgen-compression-pullback}
Let $G_s$ be as in \lk{construction.14.8.26}{Construction\nobreakspace 14.8.26\null }, let $\sigma\in\Gamma$, and let $E_\sigma\in\Norm^{\geq r}_{n,k}(\sigma)$ on $D$ have collar width $\delta_E$.
Let $\delta_0$ be as in \lk{section*.1854}{Lemma\nobreakspace 14.8.27\null \nobreakspace\textup{{\textup  {(iv)}}\null }}, and put
\[
  \Phi(x,t,p,s)=(G_s(x,p),t,p),
  \qquad
  \widetilde{\mathcal E}=\Phi^*E_\sigma^{\mathrm{unm}},
  \qquad
  \mathcal E=\widetilde{\mathcal E}\|_D
  \qquad\text{on }D\times\DSt{k}\times\sigma\times[0,1].
\]
\begin{enumerate}[label=\textup{(\roman*)}]
  \item\ilb{item:arrgen-compression-pullback-collars}
    The partition $\mathcal E$ admits uniform facet collars of width $\delta_0$.
  \item\ilb{item:arrgen-compression-pullback-strong}
    Let $M\subseteq\sigma$, let $1\leq i\leq n$, let $c\in V_i\cap(a_i,b_i)$, and let $S_0\subseteq D\cap\{x_i=c\}$ be a listed-endpoint coordinate rectangle (\lk{construction.14.8.26}{Construction\nobreakspace 14.8.26\null }).
    Assume that $S_0$ is a fixed strong separator for $E_\sigma$ over $M$ in coordinate $i$ at level $c$ (\lk{definition.14.8.14}{Definition\nobreakspace 14.8.14\null }).
    Then there exist $\lambda>0$ with $a_i+\lambda<c<b_i-\lambda$ and a closed rectangle $\widehat S\subseteq D\cap\{x_i=c\}$ containing $S_0$ in its interior relative to $D\cap\{x_i=c\}$ such that the map $(x,t,p,s,u)\mapsto(x+ue_i,t,p,s)$ pulls $\widetilde{\mathcal E}$ back to the product partition $\widetilde{\mathcal E}|_{\widehat S\times\DSt{k}\times M\times[0,1]}\times(-\lambda,\lambda)_i$.
  \item\ilb{item:arrgen-compression-pullback-unmarked}
    If $\mathcal E$ is normal, then $\mathcal E^{\mathrm{unm}}=\widetilde{\mathcal E}$ over $D$.
    In this case, every separator $S_0$ as in~\lk{section*.1858}{\textup{{\textup  {(ii)}}\null }} is a fixed strong separator for $\mathcal E$ over $M\times[0,1]$, and for $\mathcal E|_{s=s_0}$ over $M$ for every $s_0\in[0,1]$.
\end{enumerate}
\end{lemma}
\begin{proof}[prf:arrgen-compression-pullback]
\emph{Assertion~\lk{section*.1857}{\textup{{\textup  {(i)}}\null }}.}
On an exterior collar of width $\delta_0$ in coordinate $j$, $\Phi$ copies $x_j$ and its other coordinates are independent of $x_j$ (\lk{section*.1854}{Lemma\nobreakspace 14.8.27\null \nobreakspace\textup{{\textup  {(iv)}}\null }}).
The strata of $E_\sigma^{\mathrm{unm}}$ are constant in $x_j$ there (\lk{section*.1819}{Lemma\nobreakspace 14.8.13\null \nobreakspace\textup{{\textup  {(ii)}}\null }}).
Hence the preimage under $\Phi$ of every stratum is, on this collar, the product of its section over the facet with $[0,\delta_0)$.
Intersecting with the open faces of $D$ and the rows and taking connected components gives the product of the collar profile of $\mathcal E$ with $[0,\delta_0)_{\mathrm{st}}$ (\lk{definition.13.8.6}{Definition\nobreakspace 13.8.6\null }).

\emph{Assertion~\lk{section*.1858}{\textup{{\textup  {(ii)}}\null }}.}
If $M=\varnothing$, then every $0<\lambda<\min\{c-a_i,b_i-c\}$ with $\widehat S=D\cap\{x_i=c\}$ satisfies the assertion (\lk{notation.13.2.10}{Notation\nobreakspace 13.2.10\null }); assume $M\neq\varnothing$.
Let $\widehat S_0\subseteq D\cap\{x_i=c\}$ be a closed coordinate rectangle and $\rho>0$ a constant width such that $\widehat S_0\times M$ is a constant enlargement of $S_0$ for $E_\sigma$ over $M$ (\lk{definition.14.8.14}{Definition\nobreakspace 14.8.14\null }), so $a_i+\rho<c<b_i-\rho$.
Because $M\neq\varnothing$, $S_0$ lies in the interior of $\widehat S_0$ relative to $D\cap\{x_i=c\}$, so we may choose $0<\lambda<\min\{\rho,\delta/4\}$ such that $\widehat S:=S_0^{[\lambda]}\cap\{x_i=c\}$ satisfies $\widehat S\subseteq\widehat S_0$.
Then $a_i+\lambda<c<b_i-\lambda$, and $\widehat S$ is a closed coordinate rectangle in $D\cap\{x_i=c\}$ containing $S_0$ in its interior relative to $D\cap\{x_i=c\}$.
Moreover, $S_0^{[\lambda]}=\{x+ue_i:x\in\widehat S,\ \abs{u}\leq\lambda\}$ lies in the product slab $\{z+u'e_i:z\in\widehat S_0,\ \abs{u'}<\rho\}$ of $S_0$.
Because $S_0$ is a listed-endpoint coordinate rectangle and $\lambda<\delta/4<\delta$, \lk{section*.1851}{Lemma\nobreakspace 14.8.27\null \nobreakspace\textup{{\textup  {(i)}}\null }} gives $G_s(S_0^{[\lambda]},p)\subseteq S_0^{[\lambda]}$, and \lk{section*.1854}{Lemma\nobreakspace 14.8.27\null \nobreakspace\textup{{\textup  {(iv)}}\null }} shows that the coordinates $j\neq i$ of $G_s(y,p)$ are independent of $y_i$ on $S_0^{[\lambda]}$.
For fixed $(x,t,p,s)$ with $x\in\widehat S$, $t\in\DSt{k}$, $p\in M$, and $s\in[0,1]$, the points $\Phi(x+ue_i,t,p,s)$ with $\abs{u}<\lambda$ therefore have constant coordinates $j\neq i$ forming a point of $\widehat S\subseteq\widehat S_0$, while their $i$th coordinates lie in $[c-\lambda,c+\lambda]\subset(c-\rho,c+\rho)$.
Hence they all lie in a single stratum of $E_\sigma^{\mathrm{unm}}$.
Since $(-\lambda,\lambda)$ is connected, the segment $\{(x+ue_i,t,p,s):\abs{u}<\lambda\}$ lies in a single stratum of $\widetilde{\mathcal E}$, and taking connected components of the preimages of strata gives the asserted product partition.

\emph{Assertion~\lk{section*.1859}{\textup{{\textup  {(iii)}}\null }}.}
We use the coordinates of $D^n$.
The stretch $\beta_{\delta_0}^n$ maps $D$ into its interior and moves only collar coordinates, each within its collar of width $\delta_0$.
By the first paragraph, changing these coordinates one at a time preserves the strata of $\widetilde{\mathcal E}$, so $(\beta_{\delta_0}^n\times\id)^*\widetilde{\mathcal E}=\widetilde{\mathcal E}$.
Since $\mathcal E^\circ$ is the restriction of $\widetilde{\mathcal E}$ to the interior of $D$, it follows that
\[
  \mathcal E^{\mathrm{unm}}=(\beta_{\delta_0}^n\times\id)^*\mathcal E^\circ=\widetilde{\mathcal E}
  \qquad\text{over }D
\]
(\lk{construction.14.3.7}{Construction\nobreakspace 14.3.7\null }, \lk{section*.1381}{Lemma\nobreakspace 13.3.3\null \nobreakspace\textup{{\textup  {(i)}}\null }}), and this does not depend on the collar width (\lk{section*.1821}{Lemma\nobreakspace 14.8.13\null \nobreakspace\textup{{\textup  {(iv)}}\null }}).
By~\lk{section*.1858}{\textup{{\textup  {(ii)}}\null }}, $S_0$ is a fixed strong separator for $\mathcal E$ over $M\times[0,1]$, with constant enlargement $\widehat S\times(M\times[0,1])$ and width $\lambda$.
Applying \lk{section*.1837}{Lemma\nobreakspace 14.8.20\null \nobreakspace\textup{{\textup  {(iii)}}\null }} to the slice inclusion $\DSt{k}\times\sigma\to\DSt{k}\times(\sigma\times[0,1])$ at $s=s_0$ gives the claim for $\mathcal E|_{s=s_0}$ over $M$.
\end{proof}

\begin{lemma}[Directed preparation of transverse separators]
\label{lem:arrgen-directed-preparation}
Let $n\geq1$, $k\geq0$, $0\leq r\leq n$, let $\Gamma$ be a finite simplicial complex, and let $E^{(0)}=(E_\sigma^{(0)})_{\sigma\in\Gamma}$ be a face-compatible collection in $\Norm^{\geq r}_{n,k}(\sigma)$ on $D=\prod_{i=1}^n[a_i,b_i]$.
Suppose given finitely many slicing chains indexed by $\alpha$ on compact subpolyhedra $K_\alpha\subseteq U_\alpha\subseteq\abs{\Gamma}$ such that every partition of chain $\alpha$ is transverse for $e_0^*E^{(0)}$ on $U_\alpha$.
Then for sufficiently small scale constants $1=\lambda_0>\lambda_1>\cdots>\lambda_k>0$, the pullback
\[
  \mathcal E_{\mathrm{prep},\sigma}=(b_\lambda\times\id_\sigma)^*E_\sigma^{(0)}\in\Norm^{\geq r}_{n,k}\bigl(\sigma\times[0,1]\bigr)
\]
along the coordinatewise rescaling homotopy $b_\lambda\colon\DSt{k}\times[0,1]\to\DSt{k}$ (\lk{construction.13.5.14}{Construction\nobreakspace 13.5.14\null }, \lk{lemma.13.5.15}{Lemma\nobreakspace 13.5.15\null }) has the following properties.
\begin{enumerate}[label=\textup{(\roman*)}]
  \item\ilb{item:arrgen-directed-preparation-strong}
    It fixes all spatial coordinates and the initial source $t=e_0$, and for every subset $M\subseteq\sigma$, every fixed strong separator for $E_\sigma^{(0)}$ over $M$ is a fixed strong separator for $\mathcal E_{\mathrm{prep},\sigma}$ over $M\times[0,1]$ and for $\mathcal E_{\mathrm{prep},\sigma}|_s$ over $M$ for every $s\in[0,1]$.
  \item\ilb{item:arrgen-directed-preparation-transverse}
    It ends at $E_\sigma=e_\lambda^*E_\sigma^{(0)}$, and every separator $S_v$ of chain $\alpha(v)$ is transverse on the directed family $E_\sigma$ over $K_{\alpha(v)}\cap\sigma$ (\lk{section*.1764}{Definition\nobreakspace 14.7.5\null \nobreakspace\textup{{\textup  {(2)}}\null }}).
  \item\ilb{item:arrgen-directed-preparation-traces}
    Let $R$ be a member of the tuple-cell atlas of chain $\alpha$ with fixed coordinate set $J$, and let $S_v$ be a separator of this chain in a coordinate $i\notin J$.
    At every point of $S_v\cap R$ over $K_\alpha\cap\sigma$, the stratum of $E_\sigma^{\mathrm{unm}}$ has a relative spatial dimension $b$ with
    \[
      b-\abs{J}\geq(n-\abs{J})-\bigl(i-\abs{J\cap\{1,\ldots,i-1\}}\bigr)+1,
    \]
    which is the transversality bound in the coordinates that remain after deletion of $J$.
\end{enumerate}
\end{lemma}
\begin{proof}[prf:arrgen-directed-preparation]
Write $\mathcal U_\sigma=(E_\sigma^{(0)})^{\mathrm{unm}}$.
The map $b_\lambda\times\id_\sigma$ is PL and row-preserving, fixes $t=e_0$, and maps $\DSt{k}\times(M\times[0,1])$ into $\DSt{k}\times M$ for every $M\subseteq\sigma$ (\lk{lemma.13.5.15}{Lemma\nobreakspace 13.5.15\null }).
Hence $\mathcal E_{\mathrm{prep},\sigma}$ is normal (\lk{section*.1553}{Theorem\nobreakspace 13.9.1\null \nobreakspace\textup{{\textup  {(iv)}}\null }}), and applying \lk{section*.1837}{Lemma\nobreakspace 14.8.20\null \nobreakspace\textup{{\textup  {(iii)}}\null }} to $b_\lambda\times\id_\sigma$ and to the slice inclusions $\DSt{k}\times\sigma\to\DSt{k}\times(\sigma\times[0,1])$ at $s\in[0,1]$ proves~\lk{section*.1861}{\textup{{\textup  {(i)}}\null }}.

\emph{Assertion~\lk{section*.1862}{\textup{{\textup  {(ii)}}\null }}.}
Let $S_v$ be a separator of chain $\alpha$ in coordinate $i$ at level $c$, let $x\in S_v$, and let $p\in K_\alpha\cap\sigma$.
A leaf on the lower side of $S_v$ containing $x$ has upper $i$-endpoint $c$.
In a transverse presenting tree for the same partition, this endpoint comes from an ancestor separator at level $c$ containing $x$.
By transversality there and the ambient skeletal identity (\lk{section*.1768}{Lemma\nobreakspace 14.7.9\null \nobreakspace\textup{{\textup  {(iii)}}\null }}), the stratum through $x$ of the unmarked continuation of $(e_0^*E_\sigma^{(0)})_p$ has dimension at least $n-i+1$.
This continuation is the restriction of $\mathcal U_\sigma$ to $(e_0,p)$ over $D$ (\lk{section*.1821}{Lemma\nobreakspace 14.8.13\null \nobreakspace\textup{{\textup  {(iv)}}\null }}), and restricting a row chart to one point of the base preserves its spatial dimension.
Hence $S_v\times\{e_0\}\times(K_\alpha\cap\sigma)$ is disjoint from the relative skeleton $\mathcal U_\sigma^{\leq n-i}$.

The skeleton $\mathcal U_\sigma^{\leq n-i}$ is closed (\lk{section*.1818}{Lemma\nobreakspace 14.8.13\null \nobreakspace\textup{{\textup  {(i)}}\null }}, \lk{lemma.13.4.46}{Lemma\nobreakspace 13.4.46\null }).
By compactness, there is a neighbourhood $N$ of $e_0$ in $\Delta^k$ such that $S_v\times N\times(K_{\alpha(v)}\cap\sigma)$ is disjoint from $\mathcal U_\sigma^{\leq n-i_v}$ for all of the finitely many pairs $(v,\sigma)$.
In the cumulative coordinates of \lk{construction.13.5.14}{Construction\nobreakspace 13.5.14\null }, $T_i(e_\lambda(t))=\lambda_iT_i(t)\leq\lambda_1$ for every $1\leq i\leq k$ and $t\in\Delta^k$, so $e_\lambda(\Delta^k)\subseteq N$ for sufficiently small $\lambda_1$.
As $E_\sigma^{\mathrm{unm}}=(e_\lambda\times\id_\sigma)^*\mathcal U_\sigma$ over $D$, and base change preserves relative spatial dimensions, every $S_v$ is transverse on $E_\sigma$ over $K_{\alpha(v)}\cap\sigma$.

\emph{Assertion~\lk{section*.1863}{\textup{{\textup  {(iii)}}\null }}.}
Put $m=\min(\{i\}\cup J)$.
Each $j\in J$ at an interior level is supported by a separator of chain $\alpha$ in coordinate $j$ through the given point (\lk{section*.1815}{Lemma\nobreakspace 14.8.11\null \nobreakspace\textup{{\textup  {(ii)}}\null }}), and at an exterior level the normal collars give the same bound (\lk{section*.1542}{Proposition\nobreakspace 13.8.13\null \nobreakspace\textup{{\textup  {(ii)}}\null }}, \lk{section*.1510}{Lemma\nobreakspace 13.6.6\null \nobreakspace\textup{{\textup  {(iii)}}\null }}).
By~\lk{section*.1862}{\textup{{\textup  {(ii)}}\null }}, $b\geq n-m+1$.
Since $\abs{J\cap\{1,\ldots,i-1\}}\leq i-m$, the asserted bound follows.
\end{proof}

\begin{proposition}[Making transverse separators strong over one parameter]
\label{prop:arrgen-separator-collaring}
Let $n\geq1$, $k\geq0$, $0\leq r\leq n$, let $\Gamma$ be a finite simplicial complex, and let $E=(E_\sigma)_{\sigma\in\Gamma}$ be a face-compatible collection in $\Norm^{\geq r}_{n,k}(\sigma)$ on $D=\prod_{i=1}^n[a_i,b_i]$.
Suppose given finitely many slicing chains indexed by $\alpha$ on compact subpolyhedra $L_\alpha\subseteq\operatorname{int}_{\abs{\Gamma}}K_\alpha\subseteq K_\alpha\subseteq\abs{\Gamma}$ with PL cutoffs $\theta_\alpha\colon\abs{\Gamma}\to[0,1]$ equal to $1$ on $L_\alpha$ and $\supp(\theta_\alpha)\subseteq\operatorname{int}_{\abs{\Gamma}}K_\alpha$, such that every presenting-tree separator $S_v$ of chain $\alpha(v)$ is transverse on the directed family $E_\sigma$ over $K_{\alpha(v)}\cap\sigma$ (\lk{section*.1764}{Definition\nobreakspace 14.7.5\null \nobreakspace\textup{{\textup  {(2)}}\null }}).
For each $1\leq i\leq n$, let $V_i\subset[a_i,b_i]$ be a finite set of listed levels as in \lk{construction.14.8.26}{Construction\nobreakspace 14.8.26\null }, containing $a_i$, $b_i$, and all endpoints and levels of the separators $S_v$ in coordinate $i$.
For each chain $\alpha=(P_0^\alpha\preceq\cdots\preceq P_{q_\alpha}^\alpha)$, let $\cA_\alpha=\cA(P_{q_\alpha}^\alpha,\bigcup_{j=0}^{q_\alpha}\Rect(P_j^\alpha))$ be its tuple-cell atlas (\lk{construction.14.8.9}{Construction\nobreakspace 14.8.9\null }), and for every $Q\in\bigcup_\alpha\cA_\alpha$ set $L_Q=\bigcup\{K_\alpha:Q\in\cA_\alpha\}$ (with $L_Q=\abs{\Gamma}$ if $Q$ is a face of $D$).
Let $Z_{\mathrm{forb}}\subseteq D\times\abs{\Gamma}$ be a compact subpolyhedron (allowing $Z_{\mathrm{forb}}=\varnothing$) disjoint from $\bigcup_v(S_v\times K_{\alpha(v)})$.

Then for sufficiently small parameters $\delta,\varepsilon>0$ in \lk{construction.14.8.26}{Construction\nobreakspace 14.8.26\null }, setting $\mathcal E_\sigma=((G_\bullet,\id)^*E_\sigma^{\mathrm{unm}})\|_D$ (\lk{construction.14.3.7}{Construction\nobreakspace 14.3.7\null }, \lk{notation.14.3.4}{Notation\nobreakspace 14.3.4\null }) satisfies:
\begin{enumerate}[label=\textup{(\roman*)}]
  \item\ilb{item:arrgen-separator-collaring-normal}
    $\mathcal E_\sigma\in\Norm^{\geq r}_{n,k}(\sigma\times[0,1])$ is face-compatible in $\sigma\in\Gamma$ with $\mathcal E_\sigma|_{s=0}=E_\sigma$;
  \item\ilb{item:arrgen-separator-collaring-isotopy}
    for each $\sigma\in\Gamma$, there exists a PL isotopy $H\colon D\times\Delta^k\times\sigma\times[0,1]\xrightarrow{\cong}D\times\Delta^k\times\sigma\times[0,1]$ over $\Delta^k\times\sigma\times[0,1]$, equal to the identity at $s=0$, satisfying $H^*\mathcal E_\sigma=E_\sigma\times[0,1]$ and preserving $Q\times\Delta^k\times(L_Q\cap\sigma)\times[0,1]$ for every $Q\in\bigcup_\alpha\cA_\alpha$;
  \item\ilb{item:arrgen-separator-collaring-avoidance}
    $\mathcal E_\sigma=E_\sigma\times[0,1]$ on an open neighbourhood of $(Z_{\mathrm{forb}}\cap(D\times\sigma))\times\DSt{k}\times[0,1]$, and $H=\id$ on $(Z_{\mathrm{forb}}\cap(D\times\sigma))\times\Delta^k\times[0,1]$;
  \item\ilb{item:arrgen-separator-collaring-persistence}
    for every $s\in[0,1]$, every separator of chain $\alpha$ remains transverse on the directed family $\mathcal E_\sigma|_s$ over $K_\alpha\cap\sigma$, and every recorded partition of chain $\alpha$ remains transverse for the fibres of $e_0^*\mathcal E_\sigma|_s$ over $K_\alpha\cap\sigma$ and complete wherever initially complete; moreover, for every subset $M\subseteq\sigma$, every $1\leq i\leq n$, every $c\in V_i\cap(a_i,b_i)$, and every listed-endpoint coordinate rectangle $S_0\subseteq D\cap\{x_i=c\}$ (\lk{construction.14.8.26}{Construction\nobreakspace 14.8.26\null }) that is a fixed strong separator for $E_\sigma$ over $M$ in coordinate $i$ at level $c$ (\lk{definition.14.8.14}{Definition\nobreakspace 14.8.14\null }), $S_0$ is a fixed strong separator for $\mathcal E_\sigma$ over $M\times[0,1]$ and, for every $s\in[0,1]$, for $\mathcal E_\sigma|_s$ over $M$;
  \item\ilb{item:arrgen-separator-collaring-endpoint}
    at $s=1$, every separator of chain $\alpha$ is a fixed strong separator for $\mathcal E_\sigma|_{s=1}$ over $L_\alpha\cap\sigma$ (\lk{definition.14.8.14}{Definition\nobreakspace 14.8.14\null }).
\end{enumerate}
\end{proposition}
\begin{proof}[prf:arrgen-separator-collaring]
Write $\mathcal U_\sigma=E_\sigma^{\mathrm{unm}}$, let $\delta_E$ be a common collar width of the finitely many $E_\sigma$, and let $h_j$ and $\delta_0\leq\delta_E$ be as in \lk{section*.1854}{Lemma\nobreakspace 14.8.27\null \nobreakspace\textup{{\textup  {(iv)}}\null }}.

\emph{Step~1: the deformation is fixed near the avoidance locus.}
Choose a compact polyhedral neighbourhood $W_{\mathrm{forb}}\subseteq D\times\abs{\Gamma}$ of $Z_{\mathrm{forb}}$ still disjoint from $\bigcup_v(S_v\times K_{\alpha(v)})$.
By directed transversality, $S_v\times\DSt{k}\times(K_{\alpha(v)}\cap\sigma)$ is disjoint from the relative skeleton $\mathcal U_\sigma^{\leq n-i_v}$, which is closed (\lk{section*.1818}{Lemma\nobreakspace 14.8.13\null \nobreakspace\textup{{\textup  {(i)}}\null }}, \lk{lemma.13.4.46}{Lemma\nobreakspace 13.4.46\null }).
By compactness, choose $0<\delta<g/8$ so that every $S_v^{[\delta]}$ avoids $Z_{n-i_v}^{\mathrm{rel}}(\mathcal U_\sigma)$ over $K_{\alpha(v)}\cap\sigma$.
Shrinking $\delta$ further ensures $\operatorname{dist}_\infty(x,S_v)>\delta$ whenever $(x,p)\in W_{\mathrm{forb}}$ and $p\in K_{\alpha(v)}$.
Form $G_s\colon D\times\abs{\Gamma}\to D$ via \lk{construction.14.8.26}{Construction\nobreakspace 14.8.26\null } (with endpoint-closure supplied by \lk{section*.1848}{Lemma\nobreakspace 14.8.25\null \nobreakspace\textup{{\textup  {(i)}}\null }}), and put $\mathcal E_\sigma=((G_\bullet,\id)^*\mathcal U_\sigma)\|_D$.
By \lk{section*.1854}{Lemma\nobreakspace 14.8.27\null \nobreakspace\textup{{\textup  {(iv)}}\null }}, $G_s(y,q)=y$ on an open neighbourhood of $W_{\mathrm{forb}}\times[0,1]$.
Since $\mathcal U_\sigma\|_D=E_\sigma$ (\lk{section*.1820}{Lemma\nobreakspace 14.8.13\null \nobreakspace\textup{{\textup  {(iii)}}\null }}), it follows that $\mathcal E_\sigma=E_\sigma\times[0,1]$ on an open neighbourhood of $(W_{\mathrm{forb}}\cap(D\times\sigma))\times\DSt{k}\times[0,1]$.

\emph{Step~2: $\mathcal E_\sigma$ is normal.}
Write $\clamp_D\colon\R^n\to D$ for coordinatewise clamping onto $D$, and define
\begin{equations*}[rL]
  \Omega'&=\prod_{i=1}^n(a_i-h_i\delta_0/2,b_i+h_i\delta_0/2)\times\DSt{k}\times\sigma\times[0,1],\\
  G_s^{\mathrm{ext}}(x,p)&=G_s(\clamp_D(x),p)+(x-\clamp_D(x)),\\
  \Psi(x,t,p,s)&=(G_s^{\mathrm{ext}}(x,p),t,p).
\end{equations*}
The map $\Psi$ is PL and extends $(G_\bullet,\id)$ from $D$.
If $x_j\notin[a_j,b_j]$, then $\clamp_D(x)_j$ is an endpoint of $[a_j,b_j]$, which $G_s$ fixes (\lk{section*.1854}{Lemma\nobreakspace 14.8.27\null \nobreakspace\textup{{\textup  {(iv)}}\null }}), so $G_s^{\mathrm{ext}}(x,p)_j=x_j$.
Hence $\Psi$ takes values in the domain $\prod_{i=1}^n(a_i-h_i\delta_E,b_i+h_i\delta_E)\times\DSt{k}\times\sigma$ of $\mathcal U_\sigma$.

Let $(x_0,t_0,p_0,s_0)\in\Omega'$.
By \lk{section*.1819}{Lemma\nobreakspace 14.8.13\null \nobreakspace\textup{{\textup  {(ii)}}\null }}, $\Psi(x_0,t_0,p_0,s_0)$ lies in the same stratum of $\mathcal U_\sigma$ as $(G_{s_0}(\clamp_D(x_0),p_0),t_0,p_0)$.
Let $b\geq r$ be its relative spatial dimension, and let $I\subseteq\{n-b+1,\ldots,n\}$ be the dependency subset of \lk{section*.1852}{Lemma\nobreakspace 14.8.27\null \nobreakspace\textup{{\textup  {(ii)}}\null }} and \lk{section*.1853}{Lemma\nobreakspace 14.8.27\null \nobreakspace\textup{{\textup  {(iii)}}\null }} at $(\clamp_D(x_0),p_0,s_0)$.
Since clamping acts coordinatewise, near $(x_0,p_0,s_0)$ the map $G_s^{\mathrm{ext}}$ fixes $x_j$ for $j\notin I$, and its coordinates in $I$ depend only on $(x_I,p,s)$.
Since $\Psi$ also preserves $t$, \lk{section*.1480}{Lemma\nobreakspace 13.5.6\null \nobreakspace\textup{{\textup  {(ii)}}\null }} makes $\Psi$ trailing for $\mathcal U_\sigma$.
By \lk{lemma.13.5.9}{Lemma\nobreakspace 13.5.9\null }, $\mathcal V_\sigma=\Psi^*\mathcal U_\sigma$ is a flagged-stratified partition of $\Omega'$ of threshold $r$ with relative spatial dimension $b$ at $(x_0,t_0,p_0,s_0)$.

Let now $x_0\in D$.
We show that $\{n-b+1,\ldots,n\}$ contains every coordinate $j$ in which $x_0$ lies on a facet of $D$, and every coordinate $j$ that is fixed on $Q$ or defines a facet of $Q$ through $x_0$, for every $Q\in\cA_\alpha$ with $x_0\in Q$ and $p_0\in K_\alpha\cap\sigma$.
\begin{enumerate}[label=\textup{(\alph*)}]
  \item If $x_{0,j}\in\{a_j,b_j\}$, then $G_{s_0}(x_0,p_0)_j=x_{0,j}$, and the stratum of $\mathcal U_\sigma$ through $\Psi(x_0,t_0,p_0,s_0)$ contains an open segment in the direction $e_j$ (\lk{section*.1819}{Lemma\nobreakspace 14.8.13\null \nobreakspace\textup{{\textup  {(ii)}}\null }}).
    Since $(\last_bx,t,p)$ is locally injective on this stratum (\lk{definition.13.4.5}{Definition\nobreakspace 13.4.5\null }), $j\geq n-b+1$.
  \item If $x_{0,j}\in(a_j,b_j)$, then \lk{section*.1815}{Lemma\nobreakspace 14.8.11\null \nobreakspace\textup{{\textup  {(ii)}}\null }} yields a presenting-tree separator $S_w$ of chain $\alpha$ with $i_w=j$, $c_w=x_{0,j}$, and $x_0\in S_w$.
    Since $S_w$ is a listed-endpoint coordinate rectangle, \lk{section*.1851}{Lemma\nobreakspace 14.8.27\null \nobreakspace\textup{{\textup  {(i)}}\null }} gives $G_{s_0}(x_0,p_0)\in S_w$.
    Because $S_w$ avoids $Z_{n-j}^{\mathrm{rel}}(\mathcal U_\sigma)$ over $K_\alpha\cap\sigma$, we obtain $b\geq n-j+1$.
\end{enumerate}
By \lk{lemma.13.5.10}{Lemma\nobreakspace 13.5.10\null } and \lk{section*.1381}{Lemma\nobreakspace 13.3.3\null \nobreakspace\textup{{\textup  {(i)}}\null }}, $\mathcal E_\sigma=\mathcal V_\sigma\|_D$ is a substratification whose restriction to the interior of $D$ is flagged-stratified of threshold $r$.
It has uniform facet collars by \lk{section*.1857}{Lemma\nobreakspace 14.8.28\null \nobreakspace\textup{{\textup  {(i)}}\null }}, so $\mathcal E_\sigma\in\Norm^{\geq r}_{n,k}(\sigma\times[0,1])$ (\lk{definition.13.8.7}{Definition\nobreakspace 13.8.7\null }).
By \lk{section*.1859}{Lemma\nobreakspace 14.8.28\null \nobreakspace\textup{{\textup  {(iii)}}\null }},
\begin{equation}\label{eq:arrgen-separator-collaring-unmarked}
  \mathcal E_\sigma^{\mathrm{unm}}=\mathcal V_\sigma
  \qquad\text{over }D.
\end{equation}
The families $\mathcal E_\sigma$ are face-compatible because $G_s$ is defined on all of $\abs{\Gamma}$, and $G_0=\id$ gives $\mathcal E_\sigma|_{s=0}=\mathcal U_\sigma\|_D=E_\sigma$.
This proves~\lk{section*.1865}{\textup{{\textup  {(i)}}\null }}.

\emph{Step~3: the local products integrate to a relative isotopy.}
We apply \lk{theorem.12.1.12}{Theorem\nobreakspace 12.1.12\null } to the projection of $X=D\times\Delta^k\times\sigma\times[0,1]$ to $[0,1]$, preserving the map $(t,p)$ and the following labels of a point $(x,t,p,s)$: the stratum of $\mathcal U_\sigma$ containing $\Psi(x,t,p,s)$, the open face of $D$ containing $x$, and the set of those $Q\in\bigcup_\alpha\cA_\alpha$ with $(x,p)\in Q\times L_Q$.

Around every point of $X$, \lk{section*.1485}{Lemma\nobreakspace 13.5.8\null \nobreakspace\textup{{\textup  {(i)}}\null }} provides a product chart $\widetilde H\colon F_0\times V'\xrightarrow{\cong}(\Psi|_{W'})^*\mathcal U_\sigma$ over a relatively open $V'\subseteq\R^b\times\sigma\times[0,1]$ with
\[
  (\last_bx,p,s)\circ\widetilde H=\pr_{V'},
  \qquad
  t\circ\widetilde H=\sigma'\circ\pr_{F_0}.
\]
Shrink $F_0$ and $V'$ so that $V'=V_{\mathrm{tail}}\times V_\sigma\times J_0$ is a product and the chart avoids the facets of $D$ and the sets $Q\times L_Q$ that do not contain the given point, as well as the inactive facets of the remaining $Q$.
By Step~2, the active equations and inequalities of $D$ and of the remaining $Q$ involve only the coordinates of $V_{\mathrm{tail}}$.
Restricting to $D$ therefore only cuts $V_{\mathrm{tail}}$ by half-spaces, and after absorbing this factor and $V_\sigma$ into the fibre, the restriction of $\widetilde H$ is a chart over $J_0$ that preserves $(t,p)$ and the labels (\lk{definition.12.1.1}{Definition\nobreakspace 12.1.1\null }).

Over the open set $O=\operatorname{int}(W_{\mathrm{forb}}\cap(D\times\sigma))\times\Delta^k\times[0,1]$ of $X$, $G_s$ is the identity, so $(t,p)$ and the labels do not depend on $s$.
The identity is thus a prescribed product on $O$ around $(Z_{\mathrm{forb}}\cap(D\times\sigma))\times\Delta^k$ (\lk{definition.12.1.3}{Definition\nobreakspace 12.1.3\null }).
Since $X$ is compact and $[0,1]$ is PL contractible to $0$, \lk{theorem.12.1.12}{Theorem\nobreakspace 12.1.12\null } yields a PL isotopy $H$ with $H|_{s=0}=\id$ that preserves $(t,p)$ and the labels and satisfies
\[
  H=\id\quad\text{on }(Z_{\mathrm{forb}}\cap(D\times\sigma))\times\Delta^k\times[0,1].
\]
Taking rowwise connected components of the label loci gives $H^*\mathcal E_\sigma=E_\sigma\times[0,1]$.
Together with Step~1, this establishes~\lk{section*.1866}{\textup{{\textup  {(ii)}}\null }} and~\lk{section*.1867}{\textup{{\textup  {(iii)}}\null }}.

\emph{Step~4: persistence and endpoint strongness.}
Let $S_v$ be a separator of chain $\alpha$, let $x\in S_v$, $p\in K_\alpha\cap\sigma$ and $s\in[0,1]$.
By~(b) of Step~2, the stratum of $\mathcal V_\sigma$ through $(x,t,p,s)$ has relative spatial dimension at least $n-i_v+1$ for every $t\in\DSt{k}$.
Restricting a row chart to a slice of its base preserves its spatial dimension, so by \lk{equation.14.2}{Equation\nobreakspace 14.2\null } and \lk{section*.1821}{Lemma\nobreakspace 14.8.13\null \nobreakspace\textup{{\textup  {(iv)}}\null }}, $S_v$ is transverse on the directed family $\mathcal E_\sigma|_s$ over $K_\alpha\cap\sigma$, and $S_v$ is disjoint from the closed skeleton $(F^{\mathrm{unm}})^{\leq n-i_v}$ for the fibre $F=(e_0^*\mathcal E_\sigma)_{(p,s)}$.
The strata of $F$ in the interior of the node $Q_v$ are components of intersections with strata of $F^{\mathrm{unm}}$ and have the same dimensions (\lk{section*.1820}{Lemma\nobreakspace 14.8.13\null \nobreakspace\textup{{\textup  {(iii)}}\null }}).
Hence $S_v\cap Z_{n-i_v}(F\|_{Q_v})=\varnothing$, so $S_v$ is transverse for $F$ (\lk{section*.1763}{Definition\nobreakspace 14.7.5\null \nobreakspace\textup{{\textup  {(1)}}\null }}).

Every leaf $L$ of a partition in chain $\alpha$ belongs to $\cA_\alpha$ together with its coordinate faces (\lk{construction.14.8.9}{Construction\nobreakspace 14.8.9\null }).
Over $p\in K_\alpha\cap\sigma$, the isotopy $H$ therefore restricts to a face-preserving stratified PL isomorphism $(e_0^*E_\sigma)_p\|_L\cong(e_0^*\mathcal E_\sigma)_{(p,s)}\|_L$.
It preserves vertex-freeness and intrinsic normal cones (\lk{lemma.14.7.18}{Lemma\nobreakspace 14.7.18\null }), hence completeness.
For every subset $M\subseteq\sigma$, every $1\leq i\leq n$, every $c\in V_i\cap(a_i,b_i)$, and every listed-endpoint coordinate rectangle $S_0\subseteq D\cap\{x_i=c\}$ that is a fixed strong separator for $E_\sigma$ over $M$ in coordinate $i$ at level $c$, \lk{section*.1859}{Lemma\nobreakspace 14.8.28\null \nobreakspace\textup{{\textup  {(iii)}}\null }} shows that $S_0$ is a fixed strong separator for $\mathcal E_\sigma$ over $M\times[0,1]$ and, for every $s\in[0,1]$, for $\mathcal E_\sigma|_s$ over $M$.
This proves~\lk{section*.1868}{\textup{{\textup  {(iv)}}\null }}.

Finally, let $p\in L_{\alpha(v)}\cap\sigma$ and $\widehat S_v=S_v^{[\delta/8]}\cap\{x_{i_v}=c_v\}$, which contains $S_v$ in its interior relative to $D\cap\{x_{i_v}=c_v\}$.
Since $a_{i_v},b_{i_v},c_v\in V_{i_v}$ and $\varepsilon<\delta/16<g/128$, we have $a_{i_v}+\varepsilon<c_v<b_{i_v}-\varepsilon$.
By \lk{section*.1855}{Lemma\nobreakspace 14.8.27\null \nobreakspace\textup{{\textup  {(v)}}\null }}, $G_1(x+ue_{i_v},p)$ is independent of $u\in(-\varepsilon,\varepsilon)$ for $x\in\widehat S_v$, so $\mathcal V_\sigma|_{s=1}$ is a product partition on the slab $\widehat S_v\times(-\varepsilon,\varepsilon)_{i_v}$ over $L_{\alpha(v)}\cap\sigma$.
By \lk{equation.14.2}{Equation\nobreakspace 14.2\null } and \lk{section*.1821}{Lemma\nobreakspace 14.8.13\null \nobreakspace\textup{{\textup  {(iv)}}\null }}, $S_v$ is a fixed strong separator for $\mathcal E_\sigma|_{s=1}$ over $L_{\alpha(v)}\cap\sigma$ with constant enlargement $\widehat S_v\times(L_{\alpha(v)}\cap\sigma)$ and width $\varepsilon$, proving~\lk{section*.1869}{\textup{{\textup  {(v)}}\null }}.
\end{proof}

\begin{definition}[Simplicial sets with affine pullbacks]
\label{def:arrgen-affine-pullbacks}
A simplicial set $M_{\mathrm{fix}}$ has \emph{affine pullbacks} if it carries functorial maps $f^*\colon(M_{\mathrm{fix}})_p\to(M_{\mathrm{fix}})_{p'}$ for all affine maps $f\colon\Delta^{p'}\to\Delta^p$, extending its simplicial operators.
\end{definition}

\begin{hypothesis}[Admissible slicing-partition predicate]
\label{hyp:arrgen-admissible-cut-predicate}
Fix $n\geq1$, $0\leq r\leq n$, $k\geq0$, and a finite rectangular grid $\cG$ on a full-dimensional closed rectangle $D=\prod_{i=1}^n[a_i,b_i]$.
Let $M_{\mathrm{fix}}$ be a simplicial set with affine pullbacks (\lk{definition.14.8.31}{Definition\nobreakspace 14.8.31\null }), and let $\mu\colon M_{\mathrm{fix}}\to\Grid^{\geq r}_k(\cG)$ be a map commuting with affine pullbacks; for each $x\in(M_{\mathrm{fix}})_p$, write $E_x\in\Norm^{\geq r}_{n,k,p}$ on $D$ for the normal union of the grid cells of $\mu(x)$.
Suppose assigned to each pair $(x,q)$ ($x\in(M_{\mathrm{fix}})_p$, $q\in\Delta^p$) a subposet $\Cut_\pi(x,q)$ of slicing partitions of $D$ refining $\cG$ whose separators are transverse for $(e_0^*E_x)_q$, with validity domains
\[
  \operatorname{Val}^\pi_P(x)=\bigl\{q\in\Delta^p:P\in\Cut_\pi(x,q)\bigr\}.
\]
Let $\ResOp^{\pi}_{\cG;\bullet,\bullet}(M_{\mathrm{fix}})$ be the bisimplicial set over $M_{\mathrm{fix}}$ of pairs $(x,P_0\preceq\cdots\preceq P_q)$ with fixed-level partitions $P_j\in\Cut_\pi(x,u)$ for all $0\leq j\leq q$ and $u\in\Delta^p$, and let $\ResOp^{\pi,\mathrm{str}}_{\cG;\bullet,\bullet}(M_{\mathrm{fix}})\subseteq\ResOp^{\pi}_{\cG;\bullet,\bullet}(M_{\mathrm{fix}})$ be the sub-bisimplicial set of those pairs for which $P_q$ is strong for $E_x$ over $\Delta^p$ (\lk{definition.14.8.18}{Definition\nobreakspace 14.8.18\null }, \lk{lemma.14.8.20}{Lemma\nobreakspace 14.8.20\null }).
Assume:
\begin{enumerate}[label=\textup{(\arabic*)}]
  \item\ilb{item:arrgen-admissible-cut-predicate-lifts}
    For every fixed partition $P$ refining $\cG$ and every $x\in(M_{\mathrm{fix}})_p$, $\operatorname{Val}^\pi_P(x)$ is open in $\Delta^p$ and commutes strictly with affine pullbacks.
    Moreover, let $\Gamma_0\subseteq\Gamma$ be a finite ordered simplicial pair, and let
    \[
      \Gamma\longrightarrow\diag\ResOp^{\pi}_{\cG;\bullet,\bullet}(M_{\mathrm{fix}})
    \]
    be a map with simplices $(x_\sigma,a_\sigma)$ ($\sigma\in\Gamma$) that carries $\Gamma_0$ into $\diag\ResOp^{\pi,\mathrm{str}}_{\cG;\bullet,\bullet}(M_{\mathrm{fix}})$.
    Index the chains $a_\tau$ by the simplices $\tau\in\Gamma$, let $U_\tau\subseteq\abs{\Gamma}$ be the glued open validity domain of $a_\tau$, and let $L_\tau=\abs{\tau}\subseteq\operatorname{int}_{\abs{\Gamma}}K_\tau\subseteq K_\tau\subseteq U_\tau$ be compact subpolyhedra.
    Then there exists a compact subpolyhedron $Z_{\mathrm{forb}}\subseteq D\times\abs{\Gamma}$ disjoint from $\bigcup_v(S_v\times K_{\tau(v)})$, where $S_v$ ranges over the separators of presenting trees of the chains $a_{\tau(v)}$ with $\cG$ as a common strong prefix, such that the directed-preparation families $\mathcal E_{\mathrm{prep},\sigma}$ (\lk{lemma.14.8.29}{Lemma\nobreakspace 14.8.29\null }) and the slab-compression families $\mathcal E_\sigma$ fixing a neighbourhood of $Z_{\mathrm{forb}}$ (\lk{proposition.14.8.30}{Proposition\nobreakspace 14.8.30\null }) admit lifts to $M_{\mathrm{fix}}$ on every simplex $\theta\colon\Delta^m\to\sigma\times[0,1]$ of the prism triangulation of $\abs{\Gamma}\times[0,1]$:
    \begin{enumerate}[label=\textup{(\alph*)}]
      \item the lifts are compatible with face inclusions of $\Gamma$ and with all affine pullbacks along $\Delta^{m'}\to\Delta^m$ (hence define simplicial homotopies $\Gamma\times\Delta^1\to M_{\mathrm{fix}}$);
      \item the directed-preparation lift agrees with the given test $x_\sigma$ on $\sigma\times\{0\}$, and the slab-compression lift agrees with the $s=1$ slice of the directed-preparation lift on $\sigma\times\{0\}$;
      \item for every $\tau\in\Gamma$, every simplex $\theta\colon\Delta^m\to\tau\times[0,1]$ of the prism triangulation, and every $q\in\Delta^m$, every partition in the chain $a_\tau$ belongs to $\Cut_\pi(\widetilde x(\theta),q)$ for both lifted families $\widetilde x$.
    \end{enumerate}
  \item\ilb{item:arrgen-admissible-cut-predicate-filtered}
    For every $x\in(M_{\mathrm{fix}})_p$ and every $q\in\Delta^p$, the poset $\Cut_\pi(x,q)$ is nonempty and closed under finite joins $P_1\vee P_2$ (\lk{section*.1732}{Definition\nobreakspace 14.6.2\null \nobreakspace\textup{{\textup  {(2)}}\null }}).
\end{enumerate}
\end{hypothesis}

\begin{theorem}[Strong partitions resolve normal families]
\label{thm:arrgen-normalization}
Assume \lk{section*.1871}{Hypothesis\nobreakspace 14.8.32\null \nobreakspace\textup{{\textup  {(1)}}\null }} of \lk{hypothesis.14.8.32}{Hypothesis\nobreakspace 14.8.32\null }.
\begin{enumerate}[label=\textup{(\roman*)}]
  \item\ilb{item:arrgen-normalization-away-avoidance-locus}
    The inclusion
    \[
      \abs{\diag\ResOp^{\pi,\mathrm{str}}_{\cG;\bullet,\bullet}(M_{\mathrm{fix}})}
      \xrightarrow{\;\simeq\;}
      \abs{\diag\ResOp^{\pi}_{\cG;\bullet,\bullet}(M_{\mathrm{fix}})}
    \]
    is a weak equivalence.
  \item\ilb{item:arrgen-normalization-augmentations}
    If in addition \lk{section*.1872}{Hypothesis\nobreakspace 14.8.32\null \nobreakspace\textup{{\textup  {(2)}}\null }} holds, then both the inclusion and the augmentations
    \[
      \abs{\diag\ResOp^{\pi,\mathrm{str}}_{\cG;\bullet,\bullet}(M_{\mathrm{fix}})}
      \xrightarrow{\;\simeq\;}
      \abs{\diag\ResOp^{\pi}_{\cG;\bullet,\bullet}(M_{\mathrm{fix}})}
      \xrightarrow{\;\simeq\;}
      \abs{M_{\mathrm{fix}}}
    \]
    are weak equivalences.
\end{enumerate}
\end{theorem}
\begin{proof}[prf:arrgen-normalization]
\emph{Assertion~\lk{section*.1873}{\textup{{\textup  {(i)}}\null }}.}
Let $\Gamma_0\subseteq\Gamma$ be a finite ordered simplicial pair, and let $\Gamma\to\diag\ResOp^{\pi}_{\cG;\bullet,\bullet}(M_{\mathrm{fix}})$ be a map that carries $\Gamma_0$ into $\diag\ResOp^{\pi,\mathrm{str}}_{\cG;\bullet,\bullet}(M_{\mathrm{fix}})$ (\lk{lemma.14.1.4}{Lemma\nobreakspace 14.1.4\null }).
Write $x_\sigma\in(M_{\mathrm{fix}})_{\dim\sigma}$ for the underlying simplex on each $\sigma\in\Gamma$.
For each simplex $\tau\in\Gamma$ with chain $a_\tau=(P_0^\tau\preceq\cdots\preceq P_{\dim\tau}^\tau)$, we have $\operatorname{Val}^\pi_{P_j^\tau}(x_\tau)=\abs{\tau}$.
By affine-pullback compatibility of $\operatorname{Val}^\pi_{P_j^\tau}$, the open sets $\operatorname{Val}^\pi_{P_j^\tau}(x_\sigma)\subseteq\abs{\sigma}$ glue over $\sigma\in\Gamma$ to an open validity set $U_\tau=\bigcap_{j=0}^{\dim\tau}\bigcup_{\sigma\in\Gamma}\operatorname{Val}^\pi_{P_j^\tau}(x_\sigma)\subseteq\abs{\Gamma}$ containing $L_\tau=\abs{\tau}$.
Choose compact subpolyhedra $L_\tau\subseteq\operatorname{int}_{\abs{\Gamma}}K_\tau\subseteq K_\tau\subseteq U_\tau$ and PL cutoffs $\theta_\tau\colon\abs{\Gamma}\to[0,1]$ equal to $1$ on $L_\tau$ with $\supp(\theta_\tau)\subseteq\operatorname{int}_{\abs{\Gamma}}K_\tau$.

Let $Z_{\mathrm{forb}}\subseteq D\times\abs{\Gamma}$ be the disjoint compact avoidance locus supplied by \lk{section*.1871}{Hypothesis\nobreakspace 14.8.32\null \nobreakspace\textup{{\textup  {(1)}}\null }}, keeping $\cG$ as a common strong prefix of the presenting trees, and apply \lk{lemma.14.8.29}{Lemma\nobreakspace 14.8.29\null } and \lk{proposition.14.8.30}{Proposition\nobreakspace 14.8.30\null } to form the one-parameter families $\mathcal E_{\mathrm{prep},\sigma}$ and $\mathcal E_\sigma$ on $\sigma\times[0,1]$.
On every $m$-simplex $(\alpha,\zeta)$ of $\Gamma\times\Delta^1$ (where $\alpha\colon[m]\to\tau\in\Gamma$ is simplicial and $\zeta\colon[m]\to[1]$ is monotone), write $\theta=(\abs{\alpha},\abs{\zeta})\colon\Delta^m\to\tau\times[0,1]$ for the affine map $q\mapsto(\abs{\alpha}(q),\sum_{j=0}^m q_j\zeta(j))$.
By \lk{section*.1871}{Hypothesis\nobreakspace 14.8.32\null \nobreakspace\textup{{\textup  {(1)}}\null }}\textup{(a)--(c)}, pairing the compatible lifts $\widetilde x_{\mathrm{prep}}(\theta)$ and $\widetilde x_{\mathrm{comp}}(\theta)$ with the constant-level chains $\alpha^*a_\tau$ defines two simplicial homotopies
\[
  H_{\mathrm{prep}},\,H_{\mathrm{comp}}\colon\Gamma\times\Delta^1\longrightarrow\diag\ResOp^{\pi}_{\cG;\bullet,\bullet}(M_{\mathrm{fix}})
\]
extending the given test at $s=0$ of $H_{\mathrm{prep}}$ and matching at $H_{\mathrm{prep}}|_{\Gamma\times\{1\}}=H_{\mathrm{comp}}|_{\Gamma\times\{0\}}$.
Over every $\tau\in\Gamma_0$, every separator of $a_\tau$ (and of $\cG$) is initially a fixed strong separator (\lk{section*.1836}{Lemma\nobreakspace 14.8.20\null \nobreakspace\textup{{\textup  {(ii)}}\null }}, \lk{section*.1831}{Lemma\nobreakspace 14.8.19\null \nobreakspace\textup{{\textup  {(i)}}\null }}), hence remains a fixed strong separator over $\abs{\tau}\times[0,1]$ and on every slice over $\abs{\tau}$ by \lk{section*.1861}{Lemma\nobreakspace 14.8.29\null \nobreakspace\textup{{\textup  {(i)}}\null }} and \lk{section*.1868}{Proposition\nobreakspace 14.8.30\null \nobreakspace\textup{{\textup  {(iv)}}\null }}.
Since strong partitions persist under base change (\lk{section*.1837}{Lemma\nobreakspace 14.8.20\null \nobreakspace\textup{{\textup  {(iii)}}\null }}), both homotopies carry $\Gamma_0\times\Delta^1$ into $\diag\ResOp^{\pi,\mathrm{str}}_{\cG;\bullet,\bullet}(M_{\mathrm{fix}})$.
At $s=1$ of $H_{\mathrm{comp}}$, for every $\tau\in\Gamma$, every separator of $a_\tau$ is strong over $L_\tau=\abs{\tau}$ by \lk{section*.1869}{Proposition\nobreakspace 14.8.30\null \nobreakspace\textup{{\textup  {(v)}}\null }}, so $H_{\mathrm{comp}}(\Gamma\times\{1\})$ lies in $\diag\ResOp^{\pi,\mathrm{str}}_{\cG;\bullet,\bullet}(M_{\mathrm{fix}})$.
Concatenating $H_{\mathrm{prep}}$ and $H_{\mathrm{comp}}$ proves~\lk{section*.1873}{\textup{{\textup  {(i)}}\null }} by \lk{lemma.14.1.4}{Lemma\nobreakspace 14.1.4\null }.

\emph{Assertion~\lk{section*.1874}{\textup{{\textup  {(ii)}}\null }}.}
Under \lk{section*.1872}{Hypothesis\nobreakspace 14.8.32\null \nobreakspace\textup{{\textup  {(2)}}\null }}, every pointwise poset $\Cut_\pi(x,q)$ is nonempty and filtered, hence weakly contractible \cite[{Proposition~9.1.1.17, \href{https://kerodon.net/tag/02PH}{Tag\nobreakspace 02PH}}]{Lur18}.
By \lk{theorem.14.1.6}{Theorem\nobreakspace 14.1.6\null }, the augmentation $\abs{\diag\ResOp^{\pi}_{\cG;\bullet,\bullet}(M_{\mathrm{fix}})}\xrightarrow{\simeq}\abs{M_{\mathrm{fix}}}$ is a weak equivalence.
Composing with~\lk{section*.1873}{\textup{{\textup  {(i)}}\null }} yields~\lk{section*.1874}{\textup{{\textup  {(ii)}}\null }}.
\end{proof}

\begin{corollary}[Complete strong slicing partitions resolve normal families]
\label{cor:arrgen-complete-cuts-admissible}
Let $n\geq1$, $0\leq r\leq n$, $k\geq0$, and let $\cG$ be a finite rectangular grid on a full-dimensional closed rectangle $D\subset\R^n$.
\begin{enumerate}[label=\textup{(\roman*)}]
  \item\ilb{item:arrgen-complete-cuts-admissible-predicate}
    The simplicial set $M_{\mathrm{fix}}=\Grid^{\geq r}_k(\cG)$ with $\mu=\id$ and the predicate
    \[
      \Cut_\pi(x,q)=\bigl\{P\in\Cut^{\mathrm{tr}}((e_0^*E_x)_q):P\text{ refines }\cG\bigr\}
    \]
    (\lk{definition.14.8.1}{Definition\nobreakspace 14.8.1\null }) satisfy \lk{hypothesis.14.8.32}{Hypothesis\nobreakspace 14.8.32\null }\lk{section*.1871}{\textup{{\textup  {(1)}}\null }}--\lk{section*.1872}{\textup{{\textup  {(2)}}\null }} with $Z_{\mathrm{forb}}=\varnothing$.
  \item\ilb{item:arrgen-complete-cuts-admissible-equivalences}
    The inclusion and augmentations of \lk{definition.14.8.23}{Definition\nobreakspace 14.8.23\null },
    \[
      \ResOp^{\mathrm{str},\geq r}_{\cG,k}
      \xrightarrow[\;\iota_{\cG,k}\;]{\;\simeq\;}
      \ResOp^{\mathrm{tr},\geq r}_{\cG,k}
      \xrightarrow[\;\varepsilon_{\cG,k}\;]{\;\simeq\;}
      \abs{\Grid^{\geq r}_k(\cG)},
    \]
    are weak equivalences.
    In particular, on the trivial grid on $D^n$, $\iota_k\colon\ResOp^{\mathrm{str},\geq r}_{n,k}\xrightarrow{\simeq}\ResOp^{\mathrm{tr},\geq r}_{n,k}$, $\varepsilon_k\colon\ResOp^{\mathrm{tr},\geq r}_{n,k}\xrightarrow{\simeq}\abs{\Norm^{\geq r}_{n,k}}$, and $\varepsilon_k^{\mathrm{str}}\colon\ResOp^{\mathrm{str},\geq r}_{n,k}\xrightarrow{\simeq}\abs{\Norm^{\geq r}_{n,k}}$ are weak equivalences.
\end{enumerate}
\end{corollary}
\begin{proof}[prf:arrgen-complete-cuts-admissible]
By \lk{section*.1843}{Lemma\nobreakspace 14.8.22\null \nobreakspace\textup{{\textup  {(iii)}}\null }}, $M_{\mathrm{fix}}$ has affine pullbacks, and $E_{f^*x}=f^*E_x$ for every affine map $f$.
For a slicing partition $P$ refining $\cG$, the validity domain of $P$ on $x$ is $\operatorname{Val}_P^{\mathrm{c}}(e_0^*E_x)$, which is open and commutes strictly with affine pullbacks (\lk{section*.1805}{Proposition\nobreakspace 14.8.6\null \nobreakspace\textup{{\textup  {(ii)}}\null }}).

Let $P_{\cG}$ be the partition of $D$ into the top-dimensional cells of $\cG$.
It is strong for $E_x$ (\lk{section*.1841}{Lemma\nobreakspace 14.8.22\null \nobreakspace\textup{{\textup  {(i)}}\null }}), hence transverse for every fibre $(e_0^*E_x)_q$ (\lk{section*.1838}{Lemma\nobreakspace 14.8.20\null \nobreakspace\textup{{\textup  {(iv)}}\null }}).
For $P\in\Cut^{\mathrm{tr}}((e_0^*E_x)_q)$, which exists by \lk{section*.1799}{Lemma\nobreakspace 14.8.5\null \nobreakspace\textup{{\textup  {(i)}}\null }}, the join $P_{\cG}\vee P$ is transverse (\lk{section*.1800}{Lemma\nobreakspace 14.8.5\null \nobreakspace\textup{{\textup  {(ii)}}\null }}) and therefore complete (\lk{section*.1802}{Lemma\nobreakspace 14.8.5\null \nobreakspace\textup{{\textup  {(iv)}}\null }}).
Thus $\Cut_\pi(x,q)$ is nonempty, and it is closed under finite joins by \lk{section*.1801}{Lemma\nobreakspace 14.8.5\null \nobreakspace\textup{{\textup  {(iii)}}\null }}.

For \lk{section*.1871}{Hypothesis\nobreakspace 14.8.32\null \nobreakspace\textup{{\textup  {(1)}}\null }}, let a test $\Gamma_0\subseteq\Gamma$ with chains $a_\tau$ and compact sets $K_\tau$ be given, and put $Z_{\mathrm{forb}}=\varnothing$.
The partition $P_{\cG}$ is strong for the unions $E_{x_\sigma}$ over every $\sigma\in\Gamma$, so its separators are fixed strong separators for the directed-preparation families over $\sigma\times[0,1]$ and their $s=1$ slices (\lk{section*.1861}{Lemma\nobreakspace 14.8.29\null \nobreakspace\textup{{\textup  {(i)}}\null }}).
Since $P_{\cG}$ is a common prefix of the presenting trees, its separators are listed-endpoint coordinate rectangles in \lk{construction.14.8.26}{Construction\nobreakspace 14.8.26\null }, so $P_{\cG}$ is strong for the slab-compression families over $\sigma\times[0,1]$ as well (\lk{section*.1859}{Lemma\nobreakspace 14.8.28\null \nobreakspace\textup{{\textup  {(iii)}}\null }}).
Let $\mathcal E$ be one of these families on $\sigma\times[0,1]$, and let $\theta\colon\Delta^m\to\sigma\times[0,1]$ be a simplex of the prism triangulation.
By \lk{section*.1837}{Lemma\nobreakspace 14.8.20\null \nobreakspace\textup{{\textup  {(iii)}}\null }} and \lk{section*.1842}{Lemma\nobreakspace 14.8.22\null \nobreakspace\textup{{\textup  {(ii)}}\null }}, $\theta^*\mathcal E$ is the normal union of a unique $\widetilde x(\theta)\in(M_{\mathrm{fix}})_m$.
By uniqueness and \lk{section*.1843}{Lemma\nobreakspace 14.8.22\null \nobreakspace\textup{{\textup  {(iii)}}\null }}, these lifts are compatible with faces and affine pullbacks and agree with the prescribed simplices on $\sigma\times\{0\}$.
For $\tau\in\Gamma$, every partition in $a_\tau$ remains complete and transverse on the initial fibres over $\abs{\tau}\times[0,1]$, because directed preparation fixes $e_0^*E_{x_\tau}$ and by \lk{section*.1868}{Proposition\nobreakspace 14.8.30\null \nobreakspace\textup{{\textup  {(iv)}}\null }}.
This proves~\lk{section*.1876}{\textup{{\textup  {(i)}}\null }}.

The bisimplicial sets $\ResOp^{\pi}_{\cG;\bullet,\bullet}(M_{\mathrm{fix}})$ and $\ResOp^{\pi,\mathrm{str}}_{\cG;\bullet,\bullet}(M_{\mathrm{fix}})$ are those of \lk{section*.1845}{Definition\nobreakspace 14.8.23\null \nobreakspace\textup{{\textup  {(1)}}\null }} and \lk{section*.1846}{Definition\nobreakspace 14.8.23\null \nobreakspace\textup{{\textup  {(2)}}\null }}, so \lk{section*.1874}{Theorem\nobreakspace 14.8.33\null \nobreakspace\textup{{\textup  {(ii)}}\null }} gives~\lk{section*.1877}{\textup{{\textup  {(ii)}}\null }}.
\end{proof}

\section{The Free Generation Theorem}\label{sec:arrgen-cut}

We combine strong-partition normalization (\lk{theorem.14.8.33}{Theorem\nobreakspace 14.8.33\null }) with level rectification, local freezing, and left Kan extension to construct moving-slicing resolutions of arrays (\lk{proposition.14.9.10}{Proposition\nobreakspace 14.9.10\null }, \lk{lemma.14.9.11}{Lemma\nobreakspace 14.9.11\null }), and then prove the Free Generation Theorem (\lk{theorem.14.9.14}{Theorem\nobreakspace 14.9.14\null }), inertness of initial-vertex-preserving directed operators (\lk{proposition.14.9.16}{Proposition\nobreakspace 14.9.16\null }), and the computation of all lower truncations and generators (\lk{corollary.14.9.17}{Corollary\nobreakspace 14.9.17\null }).
Only the case $Z_{\mathrm{forb}}=\varnothing$ is needed for the Free Generation Theorem.
The avoidance generality in \lk{proposition.14.9.10}{Proposition\nobreakspace 14.9.10\null } is included for the cluster arrays of \lk{chapter.17}{Chapter\nobreakspace 17\null }.

\needspace{5\baselineskip}
\begin{lemma}[Levels of separated moving partitions]
\label{lem:arrgen-nonroot-separation}
Let $P_1,\ldots,P_m$ be moving slicing partitions of a moving rectangle $D$ over $\Delta^p$ with separated levels (\lk{section*.1749}{Definition\nobreakspace 14.6.12\null \nobreakspace\textup{{\textup  {(5)}}\null }}).
\begin{enumerate}[label=\textup{(\roman*)}]
  \item\ilb{item:arrgen-nonroot-separation-continuous}
    If $c\colon\Delta^p\to\R$ is continuous and $c(q)\in V_i(P_s(q))$ for every $q\in\Delta^p$ (\lk{definition.14.6.4}{Definition\nobreakspace 14.6.4\null }), then $c$ is a level of $P_s$ in coordinate $i$.
    In particular, all moving slicing trees presenting $P_s$ have the same levels in coordinate $i$.
  \item\ilb{item:arrgen-nonroot-separation-grid}
    If $\cG$ is a moving rectangular grid on $D$ with PL levels and $P_s(q)$ refines $\cG(q)$ for every $q\in\Delta^p$, then every level of $\cG$ in coordinate $i$ is a level of $P_s$ in coordinate $i$.
  \item\ilb{item:arrgen-nonroot-separation-joins}
    Suppose that $P_1\preceq\cdots\preceq P_m$ refine a fixed grid $\cG$ on a constant rectangle $D$, and let $Q_1\preceq\cdots\preceq Q_m$ be fixed slicing partitions of $D$ refining $\cG$.
    Suppose that, for every $1\leq i\leq n$, every level $c$ of $Q_1,\ldots,Q_m$ and every level $c'$ of $P_1,\ldots,P_m$ in coordinate $i$ that are not levels of $\cG$ satisfy $c\neq c'(q)$ for every $q\in\Delta^p$.
    Then $P_1,\ldots,P_m,Q_1,\ldots,Q_m$ have separated levels, and $P_1\vee Q_1\preceq\cdots\preceq P_m\vee Q_m$.
\end{enumerate}
\end{lemma}
\begin{proof}[prf:arrgen-nonroot-separation]
\emph{Assertion~\lk{section*.1879}{\textup{{\textup  {(i)}}\null }}.}
For a moving slicing tree presenting $P_s$ and $q\in\Delta^p$, the values at $q$ of its levels in coordinate $i$ form $V_i(P_s(q))$.
Indeed, every endpoint of a leaf comes from $D$ or from a cut, and the level of a cut is the upper endpoint of a leaf in its lower child.
Let $f_1<\cdots<f_t$ be the distinct levels of a separated presenting tree in coordinate $i$.
The sets $\{q\in\Delta^p:c(q)=f_l(q)\}$ are closed and disjoint and cover the connected space $\Delta^p$, so $c=f_l$ for one $l$.

\emph{Assertion~\lk{section*.1880}{\textup{{\textup  {(ii)}}\null }}.}
Let $g$ be a level of $\cG$ in coordinate $i$, let $q\in\Delta^p$, and let $L\in P_s(q)$ be a leaf containing a point with $x_i=g(q)$.
The cell of $\cG(q)$ containing $L$ has $g(q)$ as an endpoint of its $i$th interval, and so does $L$.
Hence $g(q)\in V_i(P_s(q))$, and~\lk{section*.1879}{\textup{{\textup  {(i)}}\null }} applies.

\emph{Assertion~\lk{section*.1881}{\textup{{\textup  {(iii)}}\null }}.}
By~\lk{section*.1880}{\textup{{\textup  {(ii)}}\null }}, the levels of $\cG$ are levels of $P_m$, so their order and equality relations with the levels of $P_1,\ldots,P_m$ are constant.
If $c$ and $c'$ are as in the assumption, then $c-c'$ is continuous and nowhere zero, so its sign is constant on $\Delta^p$.
This proves separation.
The joins $P_s\vee Q_s$ are defined by \lk{lemma.14.6.14}{Lemma\nobreakspace 14.6.14\null }, and they increase with $s$ because they are fibrewise least upper bounds (\lk{section*.1734}{Lemma\nobreakspace 14.6.6\null \nobreakspace\textup{{\textup  {(ii)}}\null }}).
\end{proof}

\begin{lemma}[Coordinate rectification of moving slicing levels]
\label{lem:arrgen-level-rectification}
Let $D=\prod_{i=1}^n[a_i,b_i]\subset\R^n$ be a full-dimensional closed rectangle, let $m\geq1$, and let $P_1,\ldots,P_m$ be moving slicing partitions of $D$ over $\Delta^p$ with separated levels (\lk{section*.1749}{Definition\nobreakspace 14.6.12\null \nobreakspace\textup{{\textup  {(5)}}\null }}).
\begin{enumerate}[label=\textup{(\roman*)}]
  \item\ilb{item:arrgen-moving-rectification-coordinate-slicing-levels}
    There exist fixed reference slicing partitions $P_1^{\mathrm{ref}},\ldots,P_m^{\mathrm{ref}}$ of $D$ and a jointly PL coordinatewise increasing homeomorphism $h\colon D\times\Delta^p\xrightarrow{\cong}D\times\Delta^p$ over $\Delta^p$, fixing all constant levels, that carries $P_s^{\mathrm{ref}}$ onto $P_s$ for every $1\leq s\leq m$.
    At every $q\in\Delta^p$, it carries the tuple-cell atlas $\cA^{\mathrm{ref}}$ of $P_1^{\mathrm{ref}}\vee\cdots\vee P_m^{\mathrm{ref}}$ with $\bigcup_{s=1}^m\Rect(P_s^{\mathrm{ref}})$ onto that of $P_1(q)\vee\cdots\vee P_m(q)$ with $\bigcup_{s=1}^m\Rect(P_s(q))$ (\lk{construction.14.8.9}{Construction\nobreakspace 14.8.9\null }).
  \item\ilb{item:arrgen-level-rectification-strong-overlays}
    Let $E\in\Norm^{\geq r}_{n,k,p}$ on $D$, and suppose that every $P_s$ is strong for $E$ (\lk{definition.14.8.18}{Definition\nobreakspace 14.8.18\null }).
    Let $Q_0\in\cA^{\mathrm{ref}}$ fix coordinate set $J$, and let $Q=h(Q_0\times\Delta^p)$ be the corresponding moving rectangle.
    Then
    \[
      \phi^*(E\|_Q)\in\Norm^{\geq r_J}_{n-\abs{J},k,p}
    \]
    for every jointly PL homeomorphism $\phi\colon Q_0\times\Delta^p\xrightarrow{\cong}Q$ over $\Delta^p$ that is strictly increasing in each free coordinate.
\end{enumerate}
\end{lemma}
\begin{proof}[prf:arrgen-level-rectification]
\emph{Assertion~\lk{section*.1883}{\textup{{\textup  {(i)}}\null }}.}
In each coordinate $i$, the order and equality relations among all levels of the separated family are constant on $\Delta^p$ (\lk{section*.1749}{Definition\nobreakspace 14.6.12\null \nobreakspace\textup{{\textup  {(5)}}\null }}).
Fix $q_0\in\Delta^p$, and take $P_s^{\mathrm{ref}}=P_s(q_0)$ with the values of the moving levels at $q_0$ as reference levels.
By compactness of $\Delta^p$, choose $\varepsilon>0$ such that every level other than $a_i$ and $b_i$ lies in $(a_i+\varepsilon,b_i-\varepsilon)$ over $\Delta^p$.
Applying \lk{section*.1644}{Lemma\nobreakspace 14.3.2\null \nobreakspace\textup{{\textup  {(i)}}\null }} with $M=\varnothing$ in each coordinate to the distinct reference and moving levels together with $a_i+\varepsilon$ and $b_i-\varepsilon$, and extending by $\id$ outside $(a_i+\varepsilon,b_i-\varepsilon)$, yields a jointly PL homeomorphism
\[
  h\colon D\times\Delta^p\xrightarrow{\;\cong\;}D\times\Delta^p,
  \qquad
  h(y,p)=\bigl(h_1(y_1,p),\ldots,h_n(y_n,p),p\bigr),
\]
strictly increasing in each $y_i$, carrying the reference levels to the moving levels and fixing all constant levels.
By induction down the presenting trees, $h$ carries every reference node onto the corresponding moving node.
Joins, orthant traces, and the operations that generate a tuple-cell atlas are defined by comparisons of levels, which $h$ preserves.
This gives the assertion about the atlases.

\emph{Assertion~\lk{section*.1884}{\textup{{\textup  {(ii)}}\null }}.}
Put $H(y,t,p)=(h_1(y_1,p),\ldots,h_n(y_n,p),t,p)$.
By \lk{section*.1651}{Lemma\nobreakspace 14.3.6\null \nobreakspace\textup{{\textup  {(i)}}\null }}, $F=H^*E\in\Norm^{\geq r}_{n,k,p}$.
Let $S$ be a separator of a moving slicing tree that presents $P_s$ with strong separators.
By \lk{section*.1879}{Lemma\nobreakspace 14.9.1\null \nobreakspace\textup{{\textup  {(i)}}\null }}, its level is one of the matched levels, so $h^{-1}(S)$ is a separator at a constant level of a tree presenting $P_s^{\mathrm{ref}}$.
It is strong for $F$ (\lk{section*.1832}{Lemma\nobreakspace 14.8.19\null \nobreakspace\textup{{\textup  {(ii)}}\null }}), and since it is constant, it is a fixed strong separator (\lk{section*.1831}{Lemma\nobreakspace 14.8.19\null \nobreakspace\textup{{\textup  {(i)}}\null }}).
Hence every $P_s^{\mathrm{ref}}$ is strong for $F$ over $\Delta^p$.

By \lk{lemma.14.8.17}{Lemma\nobreakspace 14.8.17\null }, $F\|_{Q_0}\in\Norm^{\geq r_J}_{n-\abs{J},k,p}$.
Since $H$ matches the open coordinate faces of $Q_0$ and $Q$, the pullback of $E\|_Q$ along the restriction of $h$ is $F\|_{Q_0}$.
Every other $\phi$ differs from this restriction by a coordinatewise increasing PL automorphism of $Q_0\times\Delta^p$ over $\Delta^p$, which preserves normality and thresholds (\lk{section*.1651}{Lemma\nobreakspace 14.3.6\null \nobreakspace\textup{{\textup  {(i)}}\null }}).
\end{proof}

\begin{lemma}[Freezing moving partitions near a parameter]
\label{lem:arrgen-local-freezing}
Let $D=\prod_{i=1}^n[a_i,b_i]$, let $\cG$ be a finite rectangular grid on $D$, let $x\in\Grid^{\geq r}_k(\cG)_p$ with normal union $E=E_x$, and fix $p_*\in\Delta^p$.
Let $P_{\mathrm{mov}}$ be a moving slicing partition of $D$ over $\Delta^p$ with separated levels that refines $\cG$ and is strong for $E$ (\lk{definition.14.8.18}{Definition\nobreakspace 14.8.18\null }), presented by a moving slicing tree $T$ with strong separators.
Call a level of $T$ \emph{nonroot} if it is not a level of $\cG$ in its coordinate.
\begin{enumerate}[label=\textup{(\roman*)}]
  \item\ilb{item:arrgen-moving-rectification-freezing-partitions-near-parameter}
    There are a compact convex neighbourhood $W\subseteq\Delta^p$ of $p_*$ and an $\varepsilon>0$ such that every replacement of the nonroot levels $c$ of $T$ by constants $c_*$ with $\abs{c_*-c(p_*)}<\varepsilon$ that keeps order and equalities defines a fixed slicing partition $P_{\mathrm{fix}}$ refining $\cG$ that is strong for $E$ over $W$.
    A PL ambient isotopy of $D$ over $W$ that preserves the strata of $E$ and the cells of $\cG$ carries every node of $T$ over $W$ to the corresponding node of the fixed tree.
    If $q\in W$ and $P_{\mathrm{mov}}(q)$ is complete for $(e_0^*E)_q$, then $P_{\mathrm{fix}}$ is complete for $(e_0^*E)_q$.
  \item\ilb{item:arrgen-local-freezing-avoidance}
    Given a compact subpolyhedron $Z_{\mathrm{forb}}\subseteq D\times\Delta^p$ disjoint from all separators of $T$, one can choose $W$ and $\varepsilon$ in~\lk{section*.1886}{\textup{{\textup  {(i)}}\null }} such that the isotopy equals $\id$ on an open neighbourhood of $Z_{\mathrm{forb}}\cap(D\times W)$.
\end{enumerate}
\end{lemma}
\begin{proof}[prf:arrgen-local-freezing]
Let $Z_{\mathrm{forb}}$ be as in~\lk{section*.1887}{\textup{{\textup  {(ii)}}\null }}, allowing $Z_{\mathrm{forb}}=\varnothing$ for~\lk{section*.1886}{\textup{{\textup  {(i)}}\null }}.

\emph{Step~1: constants.}
Distances are taken in the sup norm on $D$.
By \lk{section*.1879}{Lemma\nobreakspace 14.9.1\null \nobreakspace\textup{{\textup  {(i)}}\null }} and \lk{section*.1880}{Lemma\nobreakspace 14.9.1\null \nobreakspace\textup{{\textup  {(ii)}}\null }}, the levels of $T$ in each coordinate include those of $\cG$, and their order and equality relations are constant on $\Delta^p$.
The product slabs of a strong separator $S$ contain a neighbourhood of the compact set $S$ in $D\times\Delta^p$.
By compactness, we can choose $\rho>0$ such that:
\begin{enumerate}[label=\textup{(\alph*)}]
  \item distinct levels of $T$ in the same coordinate differ by more than $6\rho$ at every $q\in\Delta^p$;
  \item for every separator $S$ of $T$, every $(y,q)\in D\times\Delta^p$ with $\operatorname{dist}_\infty(y,S(q))\leq3\rho$ lies in the product slab of $S$ and outside $Z_{\mathrm{forb}}$.
\end{enumerate}
Put $\varepsilon=\rho/16$, and let $W=p_*+\lambda(\Delta^p-p_*)$ with $0<\lambda\leq1$ so small that $\abs{c(q)-c(p_*)}<\rho/16$ for every level $c$ of $T$ and every $q\in W$.
Then $\abs{c_*-c(q)}<\rho/8$ for every nonroot level $c$ and every $q\in W$.

\emph{Step~2: the isotopy.}
For $b\geq0$ and $v\in\R$, write $[v]_b=\max\{-b,\min\{v,b\}\}$.
For $s\in[0,1]$ and $q\in W$, put
\[
  c_s(q)=c(q)+\bigl[c_*-c(q)\bigr]_{s\rho/4}
\]
for every nonroot level $c$, and $c_s=c$ for the levels of $\cG$, so that $c_0=c$ and $c_1=c_*$.
By~(a), replacing every $c$ by $c_s$ in $T$ gives a tree $T_s$ with corresponding nodes.
For a nonroot level $c$ in coordinate $i$, let $d_c(y,q)$ be the distance from $y$ to the union of the separators $S(q)$ of $T$ in coordinate $i$ at level $c$, and put
\[
  h_{c,s}(y,q)=\Bigl(y+\bigl[c_s(q)-c(q)\bigr]_{(\rho-d_c(y,q))_+/2}\,e_i,\ q\Bigr).
\]
This is PL in $(y,q,s)$ (\lk{proposition.A.11.2}{Proposition\nobreakspace A.11.2\null }).
Since $d_c$ is $1$-Lipschitz, the displacement is $\tfrac12$-Lipschitz on every line in direction $e_i$, so $h_{c,s}$ is strictly increasing on it.
It moves points by less than $\rho/8$ and fixes all points with $d_c\geq\rho$, in particular those with $\abs{y_i-c(q)}\geq\rho$.
Hence $(y,q,s)\mapsto(h_{c,s}(y,q),s)$ is a homeomorphism of $D\times W\times[0,1]$, with PL inverse by \lk{section*.1247}{Lemma\nobreakspace 11.1.17\null \nobreakspace\textup{{\textup  {(i)}}\null }}.
Let $h_s$ be the composite of the maps $h_{c,s}$ over the distinct nonroot levels of all coordinates, in a fixed order.
This is a PL isotopy with $h_0=\id$.
By~(b), it is the identity on the open set where $d_c>\rho$ for every nonroot level $c$, which contains $Z_{\mathrm{forb}}\cap(D\times W)$.

\emph{Step~3: strata and cells.}
If $h_{c,s}$ moves $(y,q)$, then the segment from $y$ to its image lies within $2\rho$ of one separator at level $c$, hence in its product slab by~(b).
For every $t\in\DSt{k}$, this segment over $(t,q)$ lies in a single stratum of $E$ (\lk{section*.1831}{Lemma\nobreakspace 14.8.19\null \nobreakspace\textup{{\textup  {(i)}}\null }}).
It meets no level of $\cG$ in coordinate $i$, by~(a).
Therefore $h_s$ preserves the strata of $E$ and the cells of $\cG$.

\emph{Step~4: nodes.}
Let $N$ be an internal node of $T$ with separator $S$ in coordinate $i$ at level $c$, and let $y\in N(q)$.
We claim that $h_s(y,q)_i-c_s(q)$ and $y_i-c(q)$ have the same sign.
Only the maps $h_{c',s}$ for levels $c'$ in coordinate $i$ change the $i$th coordinate, and for $c'\neq c$ they preserve the interval $\abs{y_i-c'(q)}\leq\rho$, which contains neither $c(q)$ nor $c_s(q)$.
This proves the claim if $c$ is a level of $\cG$.
If $c$ is nonroot, let $y'$ be the image of $y$ under the maps that precede $h_{c,s}$ in $h_s$.
Each coordinate of $y'$ differs from that of $y$ by less than $\rho/8$, because the intervals for distinct levels in one coordinate are disjoint.
The point $y''$ with $y''_i=c(q)$ and $y''_j=y'_j$ for $j\neq i$ therefore satisfies $d_c(y'',q)<\rho/8$, so $h_{c,s}$ moves it by the full amount $c_s(q)-c(q)$.
Since $h_{c,s}$ is strictly increasing on the line through $y'$ and $y''$, the claim follows.
By induction down $T$, $h_s$ carries every node of $T$ over $W$ onto the corresponding node of $T_s$.
In particular, $P_{\mathrm{fix}}=\Leaf(T_1)$ refines $\cG$.

\emph{Step~5: strongness and completeness.}
The endpoints of a separator $S_1$ of $T_1$ differ from those of the corresponding $S(q)$ by less than $\rho/8$.
Enlarge $S_1$ by $\rho$ in the coordinates $j\neq i$, within $D$, and take normal segments of length $2\rho$.
By~(b), these segments lie in the product slab of $S$, so $S_1$ is a fixed strong separator for $E$ over $W$ (\lk{section*.1831}{Lemma\nobreakspace 14.8.19\null \nobreakspace\textup{{\textup  {(i)}}\null }}).

Let $q\in W$ be such that $P_{\mathrm{mov}}(q)$ is complete for $F=(e_0^*E)_q$.
The tree $T_1$ is transverse for $F$ (\lk{section*.1838}{Lemma\nobreakspace 14.8.20\null \nobreakspace\textup{{\textup  {(iv)}}\null }}).
For every leaf $L\in P_{\mathrm{mov}}(q)$, the map $h_1$ restricts to a face-preserving stratified PL isomorphism from $F\|_L$ to $F\|_{L_1}$ for the corresponding leaf $L_1\in P_{\mathrm{fix}}$.
It preserves vertex-freeness and intrinsic normal cones (\lk{lemma.14.7.18}{Lemma\nobreakspace 14.7.18\null }), so $P_{\mathrm{fix}}$ is complete for $F$.
\end{proof}

\begin{definition}[Moving slicing chains]
\label{def:arrgen-slicing-chains}
Fix $n\geq1$, a finite rectangular grid $\cG$ on a full-dimensional closed rectangle $D=\prod_{i=1}^n[a_i,b_i]$, and a simplicial set $M_{\mathrm{fix}}$ with affine pullbacks (\lk{definition.14.8.31}{Definition\nobreakspace 14.8.31\null }).
A bisimplicial set of \emph{moving slicing chains} over $M_{\mathrm{fix}}$ refining $\cG$ is a bisimplicial set $R^{\mathrm{mov}}$ equipped with a map to $M_{\mathrm{fix}}$ that is constant in the refinement degree $q$, closed under affine parameter pullbacks and simplicial operators in $q$, whose $(p,q)$-simplices are pairs $(x,P_0\preceq\cdots\preceq P_q)$ consisting of $x\in(M_{\mathrm{fix}})_p$ and a chain of moving slicing partitions of $D$ refining $\cG$ with separated levels on $\Delta^p$ (\lk{definition.14.6.12}{Definition\nobreakspace 14.6.12\null }).
A level of a presenting tree of a partition $P_j$ in coordinate $i$ is called a \emph{nonroot level} if it is not one of the constant levels of $\cG$ in coordinate $i$.
The \emph{fixed part} $R^{\mathrm{fix}}\subseteq R^{\mathrm{mov}}$ is the sub-bisimplicial set consisting of chains whose partitions have constant levels.
\end{definition}

\begin{definition}[Locally freezable slicing chains]
\label{def:arrgen-locally-freezable}
Let $R^{\mathrm{fix}}\subseteq R^{\mathrm{mov}}$ be moving slicing chains over a simplicial set $M_{\mathrm{fix}}$ with affine pullbacks, refining a finite rectangular grid $\cG$ on $D$ (\lk{definition.14.9.4}{Definition\nobreakspace 14.9.4\null }).
We say that $R^{\mathrm{mov}}$ is \emph{locally freezable} if, for every finite ordered simplicial complex $\Gamma$ (\lk{definition.14.1.2}{Definition\nobreakspace 14.1.2\null }) and every map $\Gamma\to\diag R^{\mathrm{mov}}$ with values $(x_\alpha,P_0^\alpha\preceq\cdots\preceq P_{\dim\alpha}^\alpha)$ on the simplices $\alpha\in\Gamma$, one can choose for every $z\in\abs{\Gamma}$ an open neighbourhood $U_z\subseteq\abs{\Gamma}$ and a fixed slicing partition $Q_z$ of $D$ refining $\cG$ such that:
\begin{enumerate}[label=\textup{(\arabic*)}]
  \item\ilb{item:arrgen-barycentric-freezing-local-constant-partitions}
    for every $z\in\abs{\Gamma}$ in the relative interior of $\beta\in\Gamma$, the set $U_z$ lies in the open star of $\beta$, and for every $\alpha\supseteq\beta$, every $q\in U_z\cap\abs{\alpha}$, every coordinate $1\leq i\leq n$, every nonroot level $c$ of $Q_z$ in coordinate $i$, and every nonroot level $c'$ of $P_\bullet^\alpha$ in coordinate $i$,
    \[
      c\neq c'(q),
    \]
    and $(i_\theta^*x_\alpha,Q_z)\in R_{\dim\theta,0}^{\mathrm{fix}}$ for every affinely embedded simplex $i_\theta\colon\theta\hookrightarrow\alpha$ with $\theta\subseteq U_z$;
  \item\ilb{item:arrgen-barycentric-freezing-joins-constant-partitions}
    for every affinely embedded simplex $i_\theta\colon\theta\hookrightarrow\alpha\in\Gamma$, every chain $Q_0\preceq\cdots\preceq Q_s$ of nonempty finite joins (\lk{section*.1734}{Lemma\nobreakspace 14.6.6\null \nobreakspace\textup{{\textup  {(ii)}}\null }}) of partitions $Q_z$ satisfying $(i_\theta^*x_\alpha,Q_z)\in R_{\dim\theta,0}^{\mathrm{fix}}$, and every moving chain $(i_\theta^*x_\alpha,P'_0\preceq\cdots\preceq P'_s)\in R^{\mathrm{mov}}$ such that, in every coordinate $i$, all nonroot levels $c$ of $Q_\bullet$ and $c'$ of $P'_\bullet$ satisfy $c\neq c'(q)$ for every $q\in\theta$, we have $(i_\theta^*x_\alpha,Q_\bullet)\in R^{\mathrm{fix}}$ and, for every $0\leq a\leq s$, both mixed chains
    \[
      P'_0\preceq\cdots\preceq P'_a\preceq P'_a\vee Q_a\preceq\cdots\preceq P'_s\vee Q_s,
      \qquad
      Q_0\preceq\cdots\preceq Q_a\preceq P'_a\vee Q_a\preceq\cdots\preceq P'_s\vee Q_s
    \]
    (\lk{section*.1881}{Lemma\nobreakspace 14.9.1\null \nobreakspace\textup{{\textup  {(iii)}}\null }}) belong to $R^{\mathrm{mov}}$ (and to $R^{\mathrm{fix}}$ whenever $P'_\bullet$ has constant levels).
\end{enumerate}
\end{definition}

\begin{lemma}[Constant-level slicing chains suffice]
\label{lem:arrgen-barycentric-freezing}
Let $R^{\mathrm{fix}}\subseteq R^{\mathrm{mov}}$ be moving slicing chains over a simplicial set $M_{\mathrm{fix}}$ with affine pullbacks refining a finite rectangular grid $\cG$ on $D$ (\lk{definition.14.9.4}{Definition\nobreakspace 14.9.4\null }).
If $R^{\mathrm{mov}}$ is locally freezable (\lk{definition.14.9.5}{Definition\nobreakspace 14.9.5\null }), then the inclusion $\abs{\diag R^{\mathrm{fix}}}\to\abs{\diag R^{\mathrm{mov}}}$ is a weak equivalence.
\end{lemma}
\begin{proof}[prf:arrgen-barycentric-freezing]
Let $\Gamma_0\subseteq\Gamma$ be a finite ordered simplicial pair, and let $\Gamma\to\diag R^{\mathrm{mov}}$ be a map that carries $\Gamma_0$ into $\diag R^{\mathrm{fix}}$.
We deform it through such maps into $\diag R^{\mathrm{fix}}$ (\lk{lemma.14.1.4}{Lemma\nobreakspace 14.1.4\null }).

\emph{Step~1: a subdivision $\Gamma'$ subordinate to the cover $\{U_z\}$.}
Choose $(U_z,Q_z)_z$ as in \lk{definition.14.9.5}{Definition\nobreakspace 14.9.5\null }.
By compactness of $\abs{\Gamma}$, choose $N\geq0$ such that the closed star of every vertex $v$ of $\Gamma_1=\Sd^N\Gamma$ lies in $U_{z_v}$ for some $z_v\in\abs{\Gamma}$.
Assign $Q_v=Q_{z_v}$ to each vertex $v\in\Gamma_1$, and on $\Gamma'=\Sd\Gamma_1=\Sd^{N+1}\Gamma$ (with $\Gamma'_0=\Sd^{N+1}\Gamma_0$) assign to each vertex $\tau\in\Gamma_1$ the finite join $Q_\tau=\bigvee_{v\in\tau}Q_v$ (\lk{section*.1734}{Lemma\nobreakspace 14.6.6\null \nobreakspace\textup{{\textup  {(ii)}}\null }}).

\emph{Step~2: the prism deformation to $(\Gamma',\Gamma'_0)$.}
We iterate the last-vertex map $\Sd\Delta^n\to\Delta^n$ (\cite[{\S III.4, p.~183}]{GJ09}).
Write $b_\sigma$ for the vertex of $\Sd^{j+1}\Gamma$ at the barycentre of $\sigma\in\Sd^j\Gamma$, and order these vertices by inclusion of simplices.
Define maps $\mu_0,\ldots,\mu_{N+1}$ from the vertices of $\Sd^j\Gamma$ to the vertices of their carrier simplices in $\Gamma$ by $\mu_0=\id$ and $\mu_{j+1}(b_\sigma)=\mu_j(\max\sigma)$.
By induction, $\mu_j$ is order-preserving on every simplex of $\Sd^j\Gamma$, and
\[
  \mu_j(w)\leq\mu_j(\max\sigma)=\mu_{j+1}(b_\sigma)
\]
for every vertex $w$ of $\sigma\in\Sd^j\Gamma$.

Triangulate $\abs{\Sd^j\Gamma}\times[0,1]$ with bottom $\Sd^j\Gamma\times\{0\}$ and top $\Sd^{j+1}\Gamma\times\{1\}$ by coning, in increasing dimension of $\sigma\in\Sd^j\Gamma$, the bottom and the triangulated sides of $\sigma\times[0,1]$ to $(b_\sigma,1)$.
In each simplex, the bottom vertices belong to the smallest simplex $\sigma$ whose barycentre is a top vertex, and we order them before the top vertices.
Assign chain index $\mu_j(w)$ at $(w,0)$ and $\mu_{j+1}(b_\sigma)$ at $(b_\sigma,1)$.
By the displayed inequality, the indices increase along every simplex.
Pull $x_\alpha$ and all moving levels back along the affine projection to $\abs{\Gamma}$ (\lk{definition.14.8.31}{Definition\nobreakspace 14.8.31\null }).
Concatenating these $N+1$ prisms deforms $(\Gamma,\Gamma_0)$ inside $\diag R^{\mathrm{mov}}$ (staying in $\diag R^{\mathrm{fix}}$ over $\abs{\Gamma_0}\times[0,1]$) to $(\Gamma',\Gamma'_0)$.
Here each $\theta=(\tau_0\subset\cdots\subset\tau_s)\in\Gamma'$ with carrier $\alpha\in\Gamma$ and affine inclusion $i_\theta\colon\theta\hookrightarrow\alpha$ carries $i_\theta^*x_\alpha$ and the moving chain $P'_\bullet=(i_\theta^*P_{\mu(\tau_0)}^\alpha\preceq\cdots\preceq i_\theta^*P_{\mu(\tau_s)}^\alpha)$, where $\mu(\tau)=\mu_{N+1}(b_\tau)$.

\emph{Step~3: the homotopies through $P'_\bullet\vee Q_{\tau_\bullet}$.}
Let $v\in\tau_s$, and let $\beta$ be the simplex of $\Gamma$ with $z_v$ in its relative interior.
Since $\theta\subseteq\tau_s\subseteq U_{z_v}$ and $U_{z_v}$ lies in the open star of $\beta$, we have $\beta\subseteq\alpha$.
By \lk{section*.1889}{Definition\nobreakspace 14.9.5\null \nobreakspace\textup{{\textup  {(1)}}\null }}, $(i_\theta^*x_\alpha,Q_v)\in R^{\mathrm{fix}}$, and in each coordinate the nonroot levels of $Q_v$ differ on $\theta$ from those of $P'_\bullet$.
The levels of $Q_{\tau_0}\preceq\cdots\preceq Q_{\tau_s}$ are levels of the partitions $Q_v$ (\lk{lemma.14.6.14}{Lemma\nobreakspace 14.6.14\null }), so \lk{section*.1890}{Definition\nobreakspace 14.9.5\null \nobreakspace\textup{{\textup  {(2)}}\null }} applies to $Q_{\tau_\bullet}$ and $P'_\bullet$.
Triangulate $\abs{\Gamma'}\times[0,1]$ by the product simplices $((\tau_0,0),\ldots,(\tau_a,0),(\tau_a,1),\ldots,(\tau_s,1))$ ($0\leq a\leq s$) over each $\theta=(\tau_0\subset\cdots\subset\tau_s)\in\Gamma'$, pulling $i_\theta^*x_\alpha$ back along $\pr_{\abs{\Gamma'}}$.
Assigning the mixed chains $P'_0\preceq\cdots\preceq P'_a\preceq P'_a\vee Q_{\tau_a}\preceq\cdots\preceq P'_s\vee Q_{\tau_s}$ defines a homotopy in $\diag R^{\mathrm{mov}}$ from $P'_\bullet$ to $P'_\bullet\vee Q_{\tau_\bullet}$, and assigning $Q_{\tau_0}\preceq\cdots\preceq Q_{\tau_a}\preceq P'_a\vee Q_{\tau_a}\preceq\cdots\preceq P'_s\vee Q_{\tau_s}$ (traversed in reverse) defines a second homotopy from $P'_\bullet\vee Q_{\tau_\bullet}$ to $Q_{\tau_\bullet}$, both remaining in $\diag R^{\mathrm{fix}}$ over $\abs{\Gamma'_0}$.
Concatenating these homotopies deforms the test into $\diag R^{\mathrm{fix}}$.
\end{proof}

\begin{lemma}[Shape evaluations by left Kan extension]
\label{lem:arrgen-left-kan-evaluator}
Assume \lk{hypothesis.14.6.16}{Hypothesis\nobreakspace 14.6.16\null }, and let $\varepsilon\colon\cR\to M$ be a slicing cell diagram (\lk{definition.14.6.18}{Definition\nobreakspace 14.6.18\null }).
For each cell $a\in\operatorname{Cell}(\cR)$, write $U_a^\natural\colon(\Delta_{\inj}^{\op})^n\to\Set$ for the subdiagram of coordinatewise strictly increasing multisimplices in $U_a$.
Suppose given for every cell $a\in\operatorname{Cell}(\cR)$ (over $\Delta^p$) a strict $(\Delta_{\inj}^{\op})^n$-map $g_a^\natural\colon\Delta^p\times U_a^\natural\to M$ satisfying $g_a^\natural(-,\rho_a)=\varepsilon(a)$ and $g_b^\natural=g_a^\natural\circ(\eta\times(U_b^\natural\to U_a^\natural))$ for every morphism $(\alpha,\eta,\delta)\colon a\to b$ in $\operatorname{Cell}(\cR)$.
Then along $j_n=(j^{\op})^n\colon(\Delta_{\inj}^{\op})^n\to(\Delta^{\op})^n$:
\begin{enumerate}[label=\textup{(\roman*)}]
  \item\ilb{item:arrgen-left-kan-evaluator-extension-strictly-increasing-shapes}
    $(j_n)_!U_a^\natural\xrightarrow{\simeq}U_a$ is an equivalence in $\Fun((\Delta^{\op})^n,\Spa)$ naturally in $a\in\operatorname{Cell}(\cR)^{\op}$;
  \item\ilb{item:arrgen-left-kan-evaluator-compatible-shape-evaluations-adjunction}
    the adjoints of the maps $\psi\abs{g_a^\natural}$ form a point $g=(g_a)_a\in\lim_{\operatorname{Cell}(\cR)}\operatorname{Shape}_X$ equipped with a path
    \[
      \rho^*g\simeq\psi\abs{\varepsilon}
      \qquad\text{in }\lim_{\operatorname{Cell}(\cR)}\operatorname{Root}_X
      \qquad(\lk{construction.14.6.21}{Construction\nobreakspace 14.6.21\null }),
    \]
    as in \lk{section*.1759}{Definition\nobreakspace 14.6.22\null \nobreakspace\textup{{\textup  {(2)}}\null }}, and there are equivalences $g_a(-,t)\simeq\psi\abs{g_a^\natural(-,t)}$ natural in $a$ and in the strictly increasing multisimplices $t\in U_a^\natural(\ell)$.
\end{enumerate}
\end{lemma}
\begin{proof}[prf:arrgen-left-kan-evaluator]
On a zero-root cell $b\in M(m)_p$, the strictly increasing multisimplices are the $\beta^*\rho_b$ for the coordinatewise injections $\beta\colon[\ell]\hookrightarrow[m]$, and the hypothesis on $g^\natural$ reads $g_b^\natural(-,\beta^*\rho_b)=M(\beta)(b)$.

\emph{Assertion~\lk{section*.1892}{\textup{{\textup  {(i)}}\null }}.}
Seed unions and integer grids are closed under taking coordinatewise image tuples.
For $y\in U_a(m')$, its image tuple $y_0\in U_a^\natural(\ell_0)$ and the coordinatewise surjection $s\colon[m']\twoheadrightarrow[\ell_0]$ therefore give $y=s^*y_0$.
The value of $(j_n)_!U_a^\natural$ at $m'$ is the colimit over the comma category of maps $j_n(\ell)\to m'$.
Its category of elements over $y$ has terminal object $(\ell_0,s,y_0)$.
Indeed, for every $(\ell,f,z)$ with $z$ strictly increasing and $f^*z=y$, the image inclusion of $f$ is the unique coordinatewise injection $\alpha$ with $\alpha s=f$ and $\alpha^*z=y_0$.
Thus each of these categories is contractible, and $(j_n)_!U_a^\natural\xrightarrow{\simeq}U_a$ is an equivalence natural in $a\in\operatorname{Cell}(\cR)^{\op}$.

\emph{Assertion~\lk{section*.1893}{\textup{{\textup  {(ii)}}\null }}.}
By naturality of $g_\bullet^\natural$, the maps $\psi\abs{g_a^\natural}\colon\abs{\Delta^p}\times U_a^\natural\to j_n^*X$ form a point of $\lim_{\operatorname{Cell}(\cR)}\Map(\abs{\Delta^p}\times U_a^\natural,j_n^*X)$.
The adjunction $(j_n)_!\dashv j_n^*$ (\cite[{Corollary~7.3.6.3, \href{https://kerodon.net/tag/030B}{Tag\nobreakspace 030B}}]{Lur18}) and~\lk{section*.1892}{\textup{{\textup  {(i)}}\null }} give an equivalence
\[
  \lim_{\operatorname{Cell}(\cR)}\Map\bigl(\abs{\Delta^p}\times U_a,X\bigr)
  \xrightarrow{\;\simeq\;}
  \lim_{\operatorname{Cell}(\cR)}\Map\bigl(\abs{\Delta^p}\times U_a^\natural,j_n^*X\bigr),
\]
which restricts maps along the inclusions $\iota_a\colon U_a^\natural\to j_n^*U_a$, since these are the units of the adjunction.
Let $g$ be a preimage of the point $(\psi\abs{g_a^\natural})_a$.
Then $(j_n^*g_a)\circ(\id\times\iota_a)\simeq\psi\abs{g_a^\natural}$ naturally in $a$, which gives the stated equivalences on the multisimplices $t\in U_a^\natural(\ell)$.

The root multisimplices $\rho_a$ are strictly increasing, so the root evaluation $\rho^*$ is the composite of the displayed equivalence with evaluation at $\rho_a$.
Evaluation at $\rho_a$ carries $(\psi\abs{g_a^\natural})_a$ to $(\psi\abs{\varepsilon(a)})_a=\psi\abs{\varepsilon}$, because $g_a^\natural(-,\rho_a)=\varepsilon(a)$.
This gives the path $\rho^*g\simeq\psi\abs{\varepsilon}$.
\end{proof}

\begin{construction}[Moving-root slicing diagram]
\label{con:arrgen-moving-cut-diagram}
Fix $n\geq1$ and $k\geq0$, and let $M\colon(\Delta_{\inj}^{\op})^n\to\sSet$ carry a strict natural map $M\to\Mov^{\geq0}_{n,k}$.
For each $m\in(\Delta_{\inj}^{\op})^n$ with every $m_i\geq1$, put $D_m=\prod_{i=1}^n[0,m_i]$ with the integer grid $\cG_m$, put $\Phi_m=\prod_{i=1}^n\Chart_{m_i}$, and let
\[
  M_{\mathrm{fix}}(m)=M(m)\times_{\Mov^{\geq0}_{n,k}(m)}\Grid^{\geq0}_{n,k}(m)\longrightarrow\Grid^{\geq0}_{n,k}(m)
\]
be the pullback along the standard-chart transport $\sigma_*$ (\lk{notation.14.4.15}{Notation\nobreakspace 14.4.15\null }), that is, the fibre of $M(m)$ over the standard lists $(j/m_i)_j$ in integer coordinates.
Suppose given for each such $m$:
\begin{enumerate}[label=\textup{(\alph*)}]
  \item an isomorphism
    \[
      M(m)\times_{\prod_{i=1}^n\operatorname{List}_{m_i}}\Phi_m
      \xrightarrow{\;\cong\;}
      M_{\mathrm{fix}}(m)\times\Phi_m,
      \qquad
      (x,\phi)\longmapsto(\phi^*x,\phi),
    \]
    over that of \lk{section*.1695}{Proposition\nobreakspace 14.4.16\null \nobreakspace\textup{{\textup  {(i)}}\null }};
  \item a slicing-partition predicate $\Cut_\pi$ on $M_{\mathrm{fix}}(m)$ for $\cG_m$ and $r=0$ as in \lk{hypothesis.14.8.32}{Hypothesis\nobreakspace 14.8.32\null } such that, for every $x\in M(m)_p$ and $u\in\Delta^p$, the set
    \[
      \Cut_\pi(x,u)=\phi(-,u)\bigl(\Cut_\pi(\phi^*x,u)\bigr)
    \]
    of slicing partitions of the root rectangle of $x$ at $u$ is the same for all chart tuples $\phi$ of the grid lists of $x$.
\end{enumerate}
Define bisimplicial sets $\cR_\pi(m)$ with augmentations $\varepsilon_\pi(m)\colon\cR_\pi(m)\to M(m)$ (constant in $q$) by:
\begin{enumerate}[label=\textup{(\arabic*)}]
  \item if some $m_i=0$, put $(\cR_\pi)_{p,q}(m)=M(m)_p$ with $\varepsilon_\pi=\id$;
  \item if every $m_i\geq1$, let $(\cR_\pi)_{p,q}(m)$ consist of pairs $(x,P_0\preceq\cdots\preceq P_q)$ with $x\in M(m)_p$ and a chain of moving slicing partitions refining the moving root grid of $x$ with separated levels on $\Delta^p$ (\lk{definition.14.6.12}{Definition\nobreakspace 14.6.12\null }) such that $P_j(u)\in\Cut_\pi(x,u)$ for every $u\in\Delta^p$ and, for every chart tuple $\phi$ of the grid lists of $x$, every $\phi^{-1}P_j$ is strong for the normal union $E_{\phi^*x}$ (\lk{definition.14.8.18}{Definition\nobreakspace 14.8.18\null }, \lk{lemma.14.8.21}{Lemma\nobreakspace 14.8.21\null }), with $\varepsilon_\pi(x,P_\bullet)=x$.
    External operators pull back $x$ and the moving levels, and refinement operators delete or repeat partitions.
\end{enumerate}
\end{construction}

\begin{lemma}[Moving-root slicing chains in a chart]
\label{lem:arrgen-moving-cut-charts}
In \lk{construction.14.9.8}{Construction\nobreakspace 14.9.8\null }, let $m\in(\Delta_{\inj}^{\op})^n$ with every $m_i\geq1$, and suppose that $M_{\mathrm{fix}}(m)$ satisfies \lk{section*.1871}{Hypothesis\nobreakspace 14.8.32\null \nobreakspace\textup{{\textup  {(1)}}\null }}.
\begin{enumerate}[label=\textup{(\roman*)}]
  \item\ilb{item:arrgen-moving-cut-charts-independence}
    Let $x\in M(m)_p$, and let $P$ be a moving slicing partition refining its moving root grid.
    If $\phi^{-1}P$ is strong for $E_{\phi^*x}$ for one chart tuple $\phi$ of the grid lists of $x$, then this holds for every chart tuple.
    The external and refinement operators make $\cR_\pi(m)$ a bisimplicial set over $M(m)$.
  \item\ilb{item:arrgen-moving-cut-charts-fixed}
    Let $R^{\mathrm{mov}}_\pi(m)$ consist of the pairs $(z,B_0\preceq\cdots\preceq B_q)$ with $z\in M_{\mathrm{fix}}(m)_p$ and a chain of moving slicing partitions of $D_m$ refining $\cG_m$, with separated levels, such that every $B_j$ is strong for $E_z$ and $B_j(u)\in\Cut_\pi(z,u)$ for every $u\in\Delta^p$.
    Then $R^{\mathrm{mov}}_\pi(m)$ is a bisimplicial set of moving slicing chains over $M_{\mathrm{fix}}(m)$ (\lk{definition.14.9.4}{Definition\nobreakspace 14.9.4\null }) with fixed part $\ResOp^{\pi,\mathrm{str}}_{\cG_m;\bullet,\bullet}(M_{\mathrm{fix}}(m))$.
    For every $q\geq0$,
    \[
      \cR_{\pi;\bullet,q}(m)\times_{\prod_{i=1}^n\operatorname{List}_{m_i}}\Phi_m
      \xrightarrow{\;\cong\;}
      R^{\mathrm{mov}}_{\pi;\bullet,q}(m)\times\Phi_m,
      \qquad
      \bigl((x,P_\bullet),\phi\bigr)\longmapsto\bigl((\phi^*x,\phi^{-1}P_\bullet),\phi\bigr)
    \]
    is an isomorphism of simplicial sets.
\end{enumerate}
\end{lemma}
\begin{proof}[prf:arrgen-moving-cut-charts]
Let $\phi$ and $\phi'$ be chart tuples of the grid lists of $x$.
The transition $h=(\phi')^{-1}\phi$ is a jointly PL homeomorphism of $D_m\times\Delta^p$ over $\Delta^p$ acting separately and strictly increasingly in each coordinate.
By \lk{lemma.14.8.21}{Lemma\nobreakspace 14.8.21\null }, it carries $E_{\phi^*x}$ to $E_{(\phi')^*x}$, since both are transported from the union of the moving array of $x$.
It also carries $\phi^{-1}P$ and its presenting trees to $(\phi')^{-1}P$ and its presenting trees.
By \lk{section*.1832}{Lemma\nobreakspace 14.8.19\null \nobreakspace\textup{{\textup  {(ii)}}\null }}, strength in the two charts is equivalent.

Let $f\colon\Delta^{p'}\to\Delta^p$ be an affine map.
Pulling back along $f$ preserves order, refinement, and separation of levels.
If $S$ is a strong separator for $E_z$ with enlargement $\widehat S$ and width $\delta$, then a normal segment of length $2\delta$ over $u'\in\Delta^{p'}$ centred on $f^*\widehat S$ maps to such a segment over $f(u')$.
It therefore lies in a single stratum of $f^*E_z=E_{f^*z}$ (\lk{section*.1843}{Lemma\nobreakspace 14.8.22\null \nobreakspace\textup{{\textup  {(iii)}}\null }}), and $f^*S$ is strong for $E_{f^*z}$ (\lk{section*.1831}{Lemma\nobreakspace 14.8.19\null \nobreakspace\textup{{\textup  {(i)}}\null }}).
For an external operator $f=\abs{\beta}$, the simplicial isomorphism~(a) of \lk{construction.14.9.8}{Construction\nobreakspace 14.9.8\null } gives $(f^*\phi)^*(f^*x)=f^*(\phi^*x)$.
The predicate pulls back because validity domains commute with affine pullbacks: for $u'\in\Delta^{p'}$, the fixed partition $B_j(f(u'))$ lies in $\Cut_\pi(z,f(u'))$ if and only if it lies in $\Cut_\pi(f^*z,u')$ (\lk{section*.1871}{Hypothesis\nobreakspace 14.8.32\null \nobreakspace\textup{{\textup  {(1)}}\null }}).
Deleting and repeating partitions preserves all conditions.
This proves~\lk{section*.1895}{\textup{{\textup  {(i)}}\null }} and the first claim of~\lk{section*.1896}{\textup{{\textup  {(ii)}}\null }}.

If the partitions $B_j$ have constant levels, then they are strong if and only if their presenting trees have fixed strong separators (\lk{section*.1879}{Lemma\nobreakspace 14.9.1\null \nobreakspace\textup{{\textup  {(i)}}\null }}, \lk{section*.1831}{Lemma\nobreakspace 14.8.19\null \nobreakspace\textup{{\textup  {(i)}}\null }}), and this holds for all $B_j$ if it holds for $B_q$ (\lk{section*.1836}{Lemma\nobreakspace 14.8.20\null \nobreakspace\textup{{\textup  {(ii)}}\null }}).
Hence the fixed part is $\ResOp^{\pi,\mathrm{str}}_{\cG_m;\bullet,\bullet}(M_{\mathrm{fix}}(m))$.
By~\lk{section*.1895}{\textup{{\textup  {(i)}}\null }} and~(b) of \lk{construction.14.9.8}{Construction\nobreakspace 14.9.8\null }, a chain over $(x,\phi)$ satisfies the conditions of $\cR_\pi(m)$ if and only if its transport by $\phi^{-1}$ satisfies those of $R^{\mathrm{mov}}_\pi(m)$.
Together with the isomorphism~(a), this gives the isomorphism in~\lk{section*.1896}{\textup{{\textup  {(ii)}}\null }}.
\end{proof}

The next proposition gives the augmentation equivalence and the shape evaluations of a moving-slicing resolution for an admissible predicate with an avoidance locus; \lk{lemma.14.9.11}{Lemma\nobreakspace 14.9.11\null } takes the complete transverse partitions refining the root grid with $Z_{\mathrm{forb}}=\varnothing$, and \lk{chapter.17}{Chapter\nobreakspace 17\null } takes cluster-admissible partitions.

\begin{proposition}[Moving-slicing resolutions from admissible predicates]
\label{prop:arrgen-avoidance-resolution}
Assume \lk{hypothesis.14.6.16}{Hypothesis\nobreakspace 14.6.16\null }, and let $M\to\Mov^{\geq0}_{n,k}$, $M_{\mathrm{fix}}(m)$, $\Cut_\pi$, and $\varepsilon_\pi\colon\cR_\pi\to M$ be as in \lk{construction.14.9.8}{Construction\nobreakspace 14.9.8\null }.
Assume:
\begin{enumerate}[label=\textup{(\arabic*)}]
  \item\ilb{item:arrgen-avoidance-resolution-open-nonempty-filtered}
    for every $m\in(\Delta_{\inj}^{\op})^n$ with all $m_i\geq1$, the isomorphism~(a) of \lk{construction.14.9.8}{Construction\nobreakspace 14.9.8\null } gives trivial Kan fibrations $M_{\mathrm{fix}}(m)\leftarrow M_{\mathrm{fix}}(m)\times\Phi_m\to M(m)$ over $\Grid^{\geq0}_{n,k}(m)\leftarrow\Grid^{\geq0}_{n,k}(m)\times\Phi_m\to\Mov^{\geq0}_{n,k}(m)$, the sets $\Cut_\pi(x,u)$ in~(b) do not depend on the chart, and $(M_{\mathrm{fix}}(m),\Cut_\pi)$ satisfies \lk{hypothesis.14.8.32}{Hypothesis\nobreakspace 14.8.32\null }\lk{section*.1871}{\textup{{\textup  {(1)}}\null }}--\lk{section*.1872}{\textup{{\textup  {(2)}}\null }};
  \item\ilb{item:arrgen-avoidance-resolution-normalization-local-freezing}
    for every $m$ with all $m_i\geq1$, every $z\in M_{\mathrm{fix}}(m)_p$, every moving strong partition $P_{\mathrm{mov}}$ for $E_z$ with separated levels refining $\cG_m$ and lying pointwise in $\Cut_\pi$, and every $p_*\in\Delta^p$, every choice of constant nonroot levels sufficiently close to those of $P_{\mathrm{mov}}$ at $p_*$ (keeping order, equalities, and $\cG_m$) defines via \lk{section*.1886}{Lemma\nobreakspace 14.9.3\null \nobreakspace\textup{{\textup  {(i)}}\null }} a fixed strong partition in $\Cut_\pi$ near $p_*$, and joins of moving strong partitions in $\Cut_\pi$ with jointly separated levels remain in $\Cut_\pi$;
  \item\ilb{item:arrgen-avoidance-resolution-moving-root-diagram-strictly-increasing-evaluation}
    restriction to root blocks makes $\varepsilon_\pi\colon\cR_\pi\to M$ a slicing cell diagram (\lk{definition.14.6.18}{Definition\nobreakspace 14.6.18\null }) compatible with chart transport, and restricting each cell $a=(x,P_\bullet)$ to strictly increasing multisimplices $t\in U_a^\natural(\ell)$ defines strict $(\Delta_{\inj}^{\op})^n$-maps $g_a^\natural\colon\Delta^p\times U_a^\natural\to M$ that match $\varepsilon_\pi(a)$ at $\rho_a$ and are natural in $a\in\operatorname{Cell}(\cR_\pi)$, as in \lk{lemma.14.9.7}{Lemma\nobreakspace 14.9.7\null }.
\end{enumerate}
Then $\psi\abs{\varepsilon_\pi}\colon\abs{\diag\cR_\pi}\xrightarrow{\simeq}X|_{(\Delta_{\inj}^{\op})^n}$ is an equivalence in $\Fun((\Delta_{\inj}^{\op})^n,\Spa)$, and there are a point $g\in\lim_{\operatorname{Cell}(\cR_\pi)}\operatorname{Shape}_X$ and a path $\rho^*g\simeq\psi\abs{\varepsilon_\pi}$ as in \lk{section*.1759}{Definition\nobreakspace 14.6.22\null \nobreakspace\textup{{\textup  {(2)}}\null }}, with $g_a(-,t)\simeq\psi\abs{g_a^\natural(-,t)}$ naturally in $a$ and $t\in U_a^\natural(\ell)$.
\end{proposition}
\begin{proof}[prf:arrgen-avoidance-resolution]
Equivalences in $\Fun((\Delta_{\inj}^{\op})^n,\Spa)$ are checked objectwise; when some $m_i=0$ we have $\varepsilon_\pi(m)=\id$.
Fix $m$ with every $m_i\geq1$, let $R^{\mathrm{mov}}_\pi(m)$ be as in \lk{section*.1896}{Lemma\nobreakspace 14.9.9\null \nobreakspace\textup{{\textup  {(ii)}}\null }}, and let $R^{\mathrm{fix}}_\pi(m)=\ResOp^{\pi,\mathrm{str}}_{\cG_m;\bullet,\bullet}(M_{\mathrm{fix}}(m))$ be its fixed part.
By~\lk{section*.1898}{\textup{{\textup  {(1)}}\null }} and \lk{theorem.14.8.33}{Theorem\nobreakspace 14.8.33\null }, we obtain weak equivalences
\[
  \abs{\diag R^{\mathrm{fix}}_\pi(m)}
  \xrightarrow{\;\simeq\;}
  \abs{\diag\ResOp^{\pi}_{\cG_m;\bullet,\bullet}\bigl(M_{\mathrm{fix}}(m)\bigr)}
  \xrightarrow{\;\simeq\;}
  \abs{M_{\mathrm{fix}}(m)}.
\]

\emph{Step~1: $R^{\mathrm{mov}}_\pi(m)$ is locally freezable.}
Let $\Gamma\to\diag R^{\mathrm{mov}}_\pi(m)$ be a finite test with values $(x_\alpha,P^\alpha_\bullet)$, and let $z\in\relint(\beta)$ with $\beta\in\Gamma$.
For every $\alpha\supseteq\beta$, take the partition in $P^\alpha_\bullet$ indexed by the last vertex of $\beta$.
These partitions restrict to the same partition over $\beta$, so they have the same fibre $P^*$ at $z$.
In each coordinate, the values of their levels at $z$ are the endpoints of the leaves of $P^*$ (\lk{section*.1879}{Lemma\nobreakspace 14.9.1\null \nobreakspace\textup{{\textup  {(i)}}\null }}).
Replace each of these endpoints that is not a level of $\cG_m$ by a nearby constant that avoids the values at $z$ of the nonroot levels of all $P^\alpha_\bullet$ ($\alpha\supseteq\beta$) in the same coordinate, keeping the order.
Let $Q_z$ be the resulting fixed partition.
If the constants are sufficiently close, then by~\lk{section*.1899}{\textup{{\textup  {(2)}}\null }} and \lk{section*.1886}{Lemma\nobreakspace 14.9.3\null \nobreakspace\textup{{\textup  {(i)}}\null }}, every $\alpha\supseteq\beta$ contains a relatively open neighbourhood $W_\alpha\subseteq\abs{\alpha}$ of $z$ over which $Q_z$ is strong and lies in $\Cut_\pi$, and over which its nonroot levels differ from those of $P^\alpha_\bullet$ in the same coordinate.
Then
\[
  U_z=\ost(\beta)\setminus\bigcup_{\alpha\supseteq\beta}\bigl(\abs{\alpha}\setminus W_\alpha\bigr)
\]
is an open neighbourhood of $z$, and since strength and membership in $\Cut_\pi$ pull back along affine maps, $(U_z,Q_z)$ satisfies \lk{section*.1889}{Definition\nobreakspace 14.9.5\null \nobreakspace\textup{{\textup  {(1)}}\null }}.

For \lk{section*.1890}{Definition\nobreakspace 14.9.5\null \nobreakspace\textup{{\textup  {(2)}}\null }}, let $Q_\bullet$ and $P'_\bullet$ be as there.
By \lk{section*.1881}{Lemma\nobreakspace 14.9.1\null \nobreakspace\textup{{\textup  {(iii)}}\null }}, all their levels are jointly separated, and the $P'_a\vee Q_a$ form a chain.
Every separator of the grafted trees that present the joins lies in a separator of one of the two trees with the same coordinate and level (\lk{section*.1734}{Lemma\nobreakspace 14.6.6\null \nobreakspace\textup{{\textup  {(ii)}}\null }}), so it is strong with the same enlargement and width.
The joins lie in $\Cut_\pi$ by~\lk{section*.1899}{\textup{{\textup  {(2)}}\null }}.
The same argument applies to the finite joins of the partitions $Q_z$.
Hence both mixed chains belong to $R^{\mathrm{mov}}_\pi(m)$, and to $R^{\mathrm{fix}}_\pi(m)$ if $P'_\bullet$ has constant levels.

By \lk{lemma.14.9.6}{Lemma\nobreakspace 14.9.6\null } and two-out-of-three, we obtain weak equivalences $\abs{\diag R^{\mathrm{fix}}_\pi(m)}\xrightarrow{\simeq}\abs{\diag R^{\mathrm{mov}}_\pi(m)}\xrightarrow{\simeq}\abs{M_{\mathrm{fix}}(m)}$.

\emph{Step~2: the moving root grid.}
For every $q\geq0$, forgetting the chart and projecting to the first factor in \lk{section*.1896}{Lemma\nobreakspace 14.9.9\null \nobreakspace\textup{{\textup  {(ii)}}\null }} give trivial Kan fibrations
\[
  R^{\mathrm{mov}}_{\pi;\bullet,q}(m)
  \xleftarrow{\;\simeq\;}
  R^{\mathrm{mov}}_{\pi;\bullet,q}(m)\times\Phi_m
  \xrightarrow{\;\simeq\;}
  (\cR_\pi)_{\bullet,q}(m),
\]
because they are pullbacks of $\Phi_m\to\Delta^0$ and of $\Phi_m\to\prod_{i=1}^n\operatorname{List}_{m_i}$ (\lk{section*.1674}{Lemma\nobreakspace 14.4.3\null \nobreakspace\textup{{\textup  {(iii)}}\null }}, \lk{proposition.A.9.10}{Proposition\nobreakspace A.9.10\null }).
They lie over the trivial Kan fibrations $M_{\mathrm{fix}}(m)\leftarrow M_{\mathrm{fix}}(m)\times\Phi_m\to M(m)$ of~\lk{section*.1898}{\textup{{\textup  {(1)}}\null }}.
By \lk{proposition.A.9.14}{Proposition\nobreakspace A.9.14\null }, all these maps induce weak equivalences on diagonals.
Two-out-of-three and Step~1 make $\abs{\varepsilon_\pi(m)}$ and $\psi\abs{\varepsilon_\pi}$ equivalences.

\emph{Step~3: shape evaluations.}
By~\lk{section*.1900}{\textup{{\textup  {(3)}}\null }}, \lk{lemma.14.9.7}{Lemma\nobreakspace 14.9.7\null } applies to the maps $g_a^\natural$ and gives $g$, the path $\rho^*g\simeq\psi\abs{\varepsilon_\pi}$, and the equivalences $g_a(-,t)\simeq\psi\abs{g_a^\natural(-,t)}$.
\end{proof}

\begin{lemma}[The moving-root slicing diagram is a moving-slicing resolution]
\label{lem:arrgen-evaluator}
Fix $n\geq1$ and $k\geq0$, and let $\varepsilon\colon\cR_k\to\Mov^{\geq0}_{n,k}$ be the specialization of \lk{construction.14.9.8}{Construction\nobreakspace 14.9.8\null } to $M=\Mov^{\geq0}_{n,k}$, with $M_{\mathrm{fix}}(m)=\Grid^{\geq0}_{n,k}(m)$, the isomorphisms of \lk{section*.1695}{Proposition\nobreakspace 14.4.16\null \nobreakspace\textup{{\textup  {(i)}}\null }}, and
\[
  \Cut_\pi(z,u)=\bigl\{P\in\Cut^{\mathrm{tr}}((e_0^*E_z)_u):P\text{ refines }\cG_m\bigr\}
  \qquad(\lk{definition.14.8.1}{Definition\nobreakspace 14.8.1\null }).
\]
For $x\in\Mov^{\geq0}_{n,k}(m)_p$ with every $m_i\geq1$, let $E_x$ be its union (\lk{lemma.14.8.21}{Lemma\nobreakspace 14.8.21\null }).
Then:
\begin{enumerate}[label=\textup{(\roman*)}]
  \item\ilb{item:arrgen-evaluator-moving-slicing-resolutions-positive-root-cells}
    restriction to root blocks makes $\varepsilon\colon\cR_k\to\Mov^{\geq0}_{n,k}$ a slicing cell diagram (\lk{definition.14.6.18}{Definition\nobreakspace 14.6.18\null });
  \item\ilb{item:arrgen-evaluator-realized-augmentation-equivalence}
    the realized augmentation $\psi_n\abs{\varepsilon}\colon\abs{\diag\cR_k}\xrightarrow{\simeq}\ArrayR{n}_k|_{(\Delta_{\inj}^{\op})^n}$ is an equivalence in $\Fun((\Delta_{\inj}^{\op})^n,\Spa)$;
  \item\ilb{item:arrgen-evaluator-contravariant-shape-inclusions-compatible-evaluations}
    there are shape evaluations $g_a\colon\abs{\Delta^p}\times U_a\to\ArrayR{n}_k$ on $\operatorname{Cell}(\cR_k)$ and a path $\rho^*g\simeq\psi_n\abs{\varepsilon}$ as in \lk{section*.1759}{Definition\nobreakspace 14.6.22\null \nobreakspace\textup{{\textup  {(2)}}\null }};
  \item\ilb{item:arrgen-evaluator-evaluation-cellwise-restriction-moving-arrays}
    for every positive-root cell $a=(x,P_\bullet)$ and every strictly increasing multisimplex $t\in U_a^\natural(\ell)$, the restrictions $E_x\|_I$ to the closed grid cells $I$ of $t$ form a moving array $x_t\in\Mov^{\geq0}_{n,k}(\ell)_p$, and $g_a(-,t)\simeq\psi_n\abs{x_t}$ naturally in $a$ and $t$;
  \item\ilb{item:arrgen-evaluator-corner-grids}
    for every positive-root cell $a=(x,P_\bullet)$ and every $P_q$-rectangle $C\in\Rect(P_q)$, we have
    \[
      g_a(-,\Box_C)\simeq\psi_n\abs{E_x\|_C},
    \]
    where $E_x\|_C$ also denotes the moving array $x_t$ for the endpoints $t$ of $C$, whose entries are the restrictions of $E_x$ to the faces of $C$.
\end{enumerate}
\end{lemma}
\begin{proof}[prf:arrgen-evaluator]
\emph{Step~1: the predicate is independent of charts.}
Let $\phi$ and $\phi'$ be chart tuples of the grid lists of $x\in\Mov^{\geq0}_{n,k}(m)_p$.
The transition $h=(\phi')^{-1}\phi$ carries $E_{\phi^*x}$ to $E_{(\phi')^*x}$ (\lk{lemma.14.8.21}{Lemma\nobreakspace 14.8.21\null }) and fixes $\cG_m$.
At every $u\in\Delta^p$, it is increasing in each coordinate, so it carries nodes, open faces, strata, and closed skeleta of the initial fibres to their counterparts with the same dimensions.
Hence it preserves transversality, and on the leaves of transverse trees it preserves vertex-freeness and intrinsic normal cones (\lk{lemma.14.7.18}{Lemma\nobreakspace 14.7.18\null }).
This gives~(b) of \lk{construction.14.9.8}{Construction\nobreakspace 14.9.8\null }.

\emph{Step~2: the moving arrays $x_t$.}
Let $a=(x,P_0\preceq\cdots\preceq P_q)$ be a positive-root cell in $(\cR_k)_{p,q}(m)$.
We first choose a chart tuple $\phi$ of the grid lists of $x$ for which all $\phi^{-1}P_j$ have constant levels.
For an arbitrary chart tuple, the integer levels are levels of the transported chain (\lk{section*.1880}{Lemma\nobreakspace 14.9.1\null \nobreakspace\textup{{\textup  {(ii)}}\null }}), and the homeomorphism of \lk{section*.1883}{Lemma\nobreakspace 14.9.2\null \nobreakspace\textup{{\textup  {(i)}}\null }} fixes them, so composing with it gives the required $\phi$.
Put $E=E_{\phi^*x}=\phi^*E_x$ and $B=\phi^{-1}P_q$.
Then $B$ is a fixed partition of $D_m$ that is strong for $E$ over $\Delta^p$ (\lk{section*.1831}{Lemma\nobreakspace 14.8.19\null \nobreakspace\textup{{\textup  {(i)}}\null }}), so $\cA(B,\Rect(B))$ is a strong carrier system, and $E\|_I\in\Norm^{\geq r_J}_{n-\abs{J},k,p}$ for every $I\in\cA(B,\Rect(B))$ fixing $J$ (\lk{section*.1835}{Lemma\nobreakspace 14.8.20\null \nobreakspace\textup{{\textup  {(i)}}\null }}).

Let $t\in U_a^\natural(\ell)$, and choose $C\in\Rect(B)$ with $t\in G_B(C)(\ell)$ (\lk{notation.14.6.5}{Notation\nobreakspace 14.6.5\null }).
No leaf in $C$ crosses a hyperplane $x_i=c$ with $c\in S_i^B(C)$, so every full-dimensional block of $C$ bounded by such hyperplanes belongs to $\Rect(B)$ (\lk{definition.14.6.4}{Definition\nobreakspace 14.6.4\null }).
Every closed cell $I$ of $t$ is a face of such a block, hence a member of $\cA(B,\Rect(B))$.
Restrictions in stages agree (\lk{section*.1381}{Lemma\nobreakspace 13.3.3\null \nobreakspace\textup{{\textup  {(i)}}\null }}), so the families $E\|_I$ are compatible.
Composing $\phi$ with the linear interpolations $[0,\ell_i]\to[0,m_i]$ of $t_i$ gives a chart tuple of the lists of $t$, and $x_t=(E_x\|_I)_I$ is a moving array in $\Mov^{\geq0}_{n,k}(\ell)_p$ (\lk{section*.1671}{Definition\nobreakspace 14.4.2\null \nobreakspace\textup{{\textup  {(2)}}\null }}).
At the root multisimplex, \lk{section*.1841}{Lemma\nobreakspace 14.8.22\null \nobreakspace\textup{{\textup  {(i)}}\null }} gives $x_{\rho_a}=x$.

For every injective spatial operator $\beta$, we claim that
\begin{equation}\label{eq:arrgen-evaluator-operators}
  \Mov^{\geq0}_{n,k}(\beta)(x_t)=x_{\beta^*t}.
\end{equation}
It suffices to omit one level $c$ of $t$ in coordinate $i$.
If $c$ is an end of the list, both sides discard the same cells.
Otherwise, let $I$ be a cell of $\beta^*t$ with $c$ in the interior of $I_i$.
The intersection $I\cap\{x_i=c\}$ is a cell of $t$, so it is contained in a fixed strong separator for $E$ at level $c$ (\lk{section*.1824}{Definition\nobreakspace 14.8.15\null \nobreakspace\textup{{\textup  {(2)}}\null }}).
By \lk{section*.1833}{Lemma\nobreakspace 14.8.19\null \nobreakspace\textup{{\textup  {(iii)}}\null }}, $E\|_I$ is obtained from the restrictions to the two sides by forgetting the face $x_i=c$, as in \lk{section*.1677}{Construction\nobreakspace 14.4.4\null \nobreakspace\textup{{\textup  {(2)}}\null }}.

\emph{Step~3: restriction to root blocks and~\lk{section*.1902}{\textup{{\textup  {(i)}}\null }}.}
Let $x$ have moving grid lists $a_{i,0}<\cdots<a_{i,m_i}$.
An injective operator $\alpha=(\theta_1,\ldots,\theta_n)\colon m\to\ell$ in $(\Delta_{\inj}^{\op})^n$ with every $\ell_i\geq1$ selects the closed root block $Q_\alpha=\prod_{i=1}^n[a_{i,\theta_i(0)},a_{i,\theta_i(\ell_i)}]$ and acts by $\cR_k(\alpha)(x,P_\bullet)=(\Mov^{\geq0}_{n,k}(\alpha)(x),P_\bullet|_{Q_\alpha})$.
By \lk{equation.14.3}{Equation\nobreakspace 14.3\null } for the operator that retains the endpoints of $Q_\alpha$, the union of $\Mov^{\geq0}_{n,k}(\alpha)(x)$ is $E_x\|_{Q_\alpha}$.
Since each $P_j$ refines the root grid, the leaves of $P_j|_{Q_\alpha}$ are $\{L\in P_j:L\subseteq Q_\alpha\}$, and they refine the grid of $\Mov^{\geq0}_{n,k}(\alpha)(x)$.
The partition $P_j|_{Q_\alpha}$ is presented by clipped trees, whose separators lie in separators of $P_j$ with the same coordinate and level (\lk{construction.14.6.3}{Construction\nobreakspace 14.6.3\null }).
Intersecting the enlargements with $Q_\alpha$ and shortening the normal segments shows that they are strong for $E_x\|_{Q_\alpha}$ (\lk{section*.1831}{Lemma\nobreakspace 14.8.19\null \nobreakspace\textup{{\textup  {(i)}}\null }}).
In particular, they are transverse on all initial fibres (\lk{section*.1838}{Lemma\nobreakspace 14.8.20\null \nobreakspace\textup{{\textup  {(iv)}}\null }}), and $(E_x\|_{Q_\alpha})\|_L=E_x\|_L$ for every leaf $L\subseteq Q_\alpha$, so $P_j|_{Q_\alpha}$ is complete.
Hence $\cR_k(\alpha)(x,P_\bullet)\in(\cR_k)_{p,q}(\ell)$.
If some $\ell_i=0$ (or $m_i=0$), $\cR_k(\alpha)$ acts via $\Mov^{\geq0}_{n,k}(\alpha)$.
These operators are functorial by \lk{lemma.14.4.5}{Lemma\nobreakspace 14.4.5\null } and because restriction to nested blocks selects leaves.
They depend only on the order of the endpoints, so they commute with chart transport and with the external and refinement operators of \lk{section*.1895}{Lemma\nobreakspace 14.9.9\null \nobreakspace\textup{{\textup  {(i)}}\null }}.
This makes $\varepsilon\colon\cR_k\to\Mov^{\geq0}_{n,k}$ a slicing cell diagram.

\emph{Step~4: the strict evaluations.}
For a positive-root cell $a$, let $g_a^\natural(-,t)$ be the simplex $x_t$.
It is compatible with external operators, because restriction to cells commutes with pullback along $\Delta^{p'}\to\Delta^p$, and \lk{equation.14.3}{Equation\nobreakspace 14.3\null } makes $g_a^\natural\colon\Delta^p\times U_a^\natural\to\Mov^{\geq0}_{n,k}$ a strict $(\Delta_{\inj}^{\op})^n$-map with $g_a^\natural(-,\rho_a)=x$.
For a zero-root cell $b$, put $g_b^\natural(-,\beta^*\rho_b)=\Mov^{\geq0}_{n,k}(\beta)(b)$.
Let $(\alpha,\eta,\delta)\colon a\to b$ be a morphism in $\operatorname{Cell}(\cR_k)$.
The map $U_b^\natural\to U_a^\natural$ keeps the levels of a multisimplex and sends $\rho_b$ to $\alpha^*\rho_a$ (\lk{lemma.14.6.19}{Lemma\nobreakspace 14.6.19\null }).
If $b$ is a positive-root cell, then $(E_x\|_{Q_\alpha})\|_I=E_x\|_I$ for all cells $I$ in $Q_\alpha$, and if $b$ is a zero-root cell, then \lk{equation.14.3}{Equation\nobreakspace 14.3\null } applies to $\alpha^*\rho_a$.
In both cases, $g_b^\natural=g_a^\natural\circ(\eta\times(U_b^\natural\to U_a^\natural))$.

\emph{Step~5: conclusion.}
We apply \lk{proposition.14.9.10}{Proposition\nobreakspace 14.9.10\null } to $M=\Mov^{\geq0}_{n,k}$, which is Kan-valued (\lk{proposition.14.4.16}{Proposition\nobreakspace 14.4.16\null }), the reduced Segal space $\ArrayR{n}_k$ (\lk{section*.1707}{Proposition\nobreakspace 14.4.22\null \nobreakspace\textup{{\textup  {(i)}}\null }}), and $\psi_n$ (\lk{construction.14.4.21}{Construction\nobreakspace 14.4.21\null }).
For its condition~\lk{section*.1898}{\textup{{\textup  {(1)}}\null }}, the trivial Kan fibrations are given by \lk{section*.1695}{Proposition\nobreakspace 14.4.16\null \nobreakspace\textup{{\textup  {(i)}}\null }} and \lk{section*.1674}{Lemma\nobreakspace 14.4.3\null \nobreakspace\textup{{\textup  {(iii)}}\null }}, the predicate is independent of charts by Step~1, and it is admissible by \lk{section*.1876}{Corollary\nobreakspace 14.8.34\null \nobreakspace\textup{{\textup  {(i)}}\null }} for the grid $\cG_m$ on $D_m$.
Condition~\lk{section*.1899}{\textup{{\textup  {(2)}}\null }} holds by \lk{lemma.14.9.3}{Lemma\nobreakspace 14.9.3\null } and \lk{section*.1801}{Lemma\nobreakspace 14.8.5\null \nobreakspace\textup{{\textup  {(iii)}}\null }}, and condition~\lk{section*.1900}{\textup{{\textup  {(3)}}\null }} by Steps~3 and~4.
This yields~\lk{section*.1903}{\textup{{\textup  {(ii)}}\null }}--\lk{section*.1905}{\textup{{\textup  {(iv)}}\null }}.
Evaluating~\lk{section*.1905}{\textup{{\textup  {(iv)}}\null }} at the endpoints of $C\in\Rect(P_q)$, which generate the corner grid $\Box_C$, yields~\lk{section*.1906}{\textup{{\textup  {(v)}}\null }}.
\end{proof}

\begin{lemma}[Thresholds of cone caps]
\label{lem:arrgen-coarsening}
Fix $n\geq1$, $k\geq0$, and $1\leq i\leq n$, and put $d=n-i+1$.
Let $E$ be a normal family on a fixed or moving $n$-rectangle $Q(q)=\prod_{j=1}^n[u_j(q),v_j(q)]$ ($q\in\Delta^p$) over $\DSt{k}\times\Delta^p$ whose initial-source fibres $(e_0^*E)_q$ are intrinsic normal cones (\lk{definition.14.7.12}{Definition\nobreakspace 14.7.12\null }).
Let $c\colon\Delta^p\to\R$ be a constant or moving PL function with $u_i(q)<c(q)<v_i(q)$ for every $q\in\Delta^p$ such that the separator $x_i=c(q)$ is transverse for $(e_0^*E)_q$ at every $q\in\Delta^p$.
Write $E_{\mathrm{cap}}$ for the face-refined restriction of $E$ to the cap side of $\{x_i=c\}$ not containing the interior vertex of $e_0^*E$ (\lk{lemma.14.8.3}{Lemma\nobreakspace 14.8.3\null }, \lk{notation.14.3.4}{Notation\nobreakspace 14.3.4\null }).
If $E_{\mathrm{cap}}$ is a normal family over $\DSt{k}\times\Delta^p$ (\lk{convention.14.3.3}{Convention\nobreakspace 14.3.3\null }, \lk{definition.14.4.2}{Definition\nobreakspace 14.4.2\null }), then $E_{\mathrm{cap}}$ has threshold $d$ on its directed family.
\end{lemma}
\begin{proof}[prf:arrgen-coarsening]
{\emergencystretch=3em
Matching the levels $-1$ and $1$ in each coordinate $j$ with $u_j$ and $v_j$, and $0$ in coordinate $i$ with $c$, gives a jointly PL chart $D^n\times\Delta^p\cong\{(x,q):x\in Q(q)\}$ over $\Delta^p$ that is increasing in each coordinate (\lk{section*.1644}{Lemma\nobreakspace 14.3.2\null \nobreakspace\textup{{\textup  {(i)}}\null }}).
Changes of such charts preserve normality and thresholds (\lk{section*.1651}{Lemma\nobreakspace 14.3.6\null \nobreakspace\textup{{\textup  {(i)}}\null }}).
By \lk{section*.1556}{Proposition\nobreakspace 13.10.1\null \nobreakspace\textup{{\textup  {(i)}}\null }} in this chart, the unique interior $0$-stratum $o(q)$ of $(e_0^*E)_q$ varies continuously on $\Delta^p$.
Since $o_i(q)\neq c(q)$ on connected $\Delta^p$ (\lk{lemma.14.8.3}{Lemma\nobreakspace 14.8.3\null }), the vertex stays on one side of $\{x_i=c\}$, so $E_{\mathrm{cap}}$ is well defined on a fixed or moving $n$-rectangle.
By \lk{lemma.14.8.3}{Lemma\nobreakspace 14.8.3\null }, every fibre $(e_0^*E_{\mathrm{cap}})_q$ has threshold $d=n-i+1$.
The chart restricts to a chart of the cap on a fixed half of $D^n$ and preserves relative spatial dimensions, so $e_0^*E_{\mathrm{cap}}$ has threshold $d$ on $D^n$.
Then \lk{lemma.13.10.6}{Lemma\nobreakspace 13.10.6\null } gives $E_{\mathrm{cap}}$ threshold $d$ on its entire directed family.\par}
\end{proof}

\begin{lemma}[Inductive step of free generation]
\label{lem:arrgen-free-generation-step}
Let $n\geq1$, and assume that $\ArrayR{n-1}_k$ (\lk{definition.14.5.5}{Definition\nobreakspace 14.5.5\null }) lies in the essential image of $N_{n-1}\colon\Free_{n-1}\hookrightarrow\Seg_{n-1}$ for every $k\geq0$ (\lk{theorem.A.3.6}{Theorem\nobreakspace A.3.6\null }, \lk{definition.2.1.5}{Definition\nobreakspace 2.1.5\null }), so that $\ArrayR{n-1}_\bullet$ lifts to a functor $\Delta^{\op}\to\Free_{n-1}$, and that for every $\alpha\colon[\ell]\to[k]$ in $\Delta$ with $\alpha(0)=0$, the induced functor $\alpha^*\colon\ArrayR{n-1}_k\inertto\ArrayR{n-1}_\ell$ in $\Free_{n-1}$ is inert (\lk{definition.1.2.11}{Definition\nobreakspace 1.2.11\null }).
For each $k\geq0$, write $\partial_{\mathrm{atom}}\colon(\PastR{n}_k)_{\mathrm{atom}}\to\Map(\partial c_n,\ArrayR{n-1}_k)$ for the restriction of the boundary map $\PastR{n}_k\to\partial\PastR{n}_k\simeq\Map(\partial c_n,\ArrayR{n-1}_k)$ (\lk{theorem.14.5.11}{Theorem\nobreakspace 14.5.11\null }) to the space of atomic families (\lk{definition.14.7.3}{Definition\nobreakspace 14.7.3\null }).
Then:
\begin{enumerate}[label=\textup{(\roman*)}]
  \item\ilb{item:arrgen-free-generation-step-free}
    for every $k\geq0$, the evaluation morphism
    \[
      \ev_k\colon N_n\bigl(\ArrayR{n-1}_k[\partial_{\mathrm{atom}}]\bigr)\xrightarrow{\;\simeq\;}\ArrayR{n}_k
    \]
    is an equivalence in $\Seg_n$, lifting $\ArrayR{n}_\bullet$ to $\Delta^{\op}\to\Free_n$ and identifying $\Gen_n(\ArrayR{n}_k)$ (\lk{notation.2.6.4}{Notation\nobreakspace 2.6.4\null }) with $(\PastR{n}_k)_{\mathrm{atom}}\subseteq\PastR{n}_k$;
  \item\ilb{item:arrgen-free-generation-step-inert}
    for every $\alpha\colon[\ell]\to[k]$ in $\Delta$ with $\alpha(0)=0$, the induced functor $\alpha^*\colon\ArrayR{n}_k\inertto\ArrayR{n}_\ell$ in $\Free_n$ is inert.
\end{enumerate}
\end{lemma}
\begin{proof}[prf:arrgen-free-generation-step]
\emph{Assertion~\lk{section*.1909}{\textup{{\textup  {(i)}}\null }}.}
Fix $k\geq0$, and set $\cK_k=\varphi_k(\abs{(\Norm_{n,k})_{\mathrm{atom}}})=\psi_n\abs{\Mov^{\mathrm{cone}}_{n,k}}\subseteq\ArrayR{n}_k(1^n)$ (\lk{definition.14.7.13}{Definition\nobreakspace 14.7.13\null }, \lk{section*.1795}{Proposition\nobreakspace 14.7.21\null \nobreakspace\textup{{\textup  {(ii)}}\null }}).
By \lk{section*.1723}{Theorem\nobreakspace 14.5.11\null \nobreakspace\textup{{\textup  {(ii)}}\null }}, \lk{section*.1728}{Proposition\nobreakspace 14.5.14\null \nobreakspace\textup{{\textup  {(i)}}\null }}, and \lk{section*.54}{Proposition\nobreakspace 1.1.24\null \nobreakspace\textup{{\textup  {(i)}}\null }}, $\operatorname{Low}(\ArrayR{n}_k)\simeq N_n\ArrayR{n-1}_k$ maps by equivalence onto the levelwise component union $\ArrayR{n}^{\geq1}_k\to\ArrayR{n}_k$, which is an equivalence at every $m$ with some $m_i=0$ (\lk{section*.1707}{Proposition\nobreakspace 14.4.22\null \nobreakspace\textup{{\textup  {(i)}}\null }}); thus \lk{hypothesis.14.6.9}{Hypothesis\nobreakspace 14.6.9\null } holds.
For every $1\leq i\leq n$, by \lk{proposition.14.5.13}{Proposition\nobreakspace 14.5.13\null } and \lk{section*.1729}{Proposition\nobreakspace 14.5.14\null \nobreakspace\textup{{\textup  {(ii)}}\null }}, $\ArrayR{n}^{\geq n-i+1}_k(1^n)$ is the essential image of the $(n-i+1)$-fold spatial degeneracy from $\ArrayR{n}_k(1^{i-1}0^{n-i+1})$.
Since every geometric atom has a unique $0$-dimensional stratum (\lk{definition.14.7.2}{Definition\nobreakspace 14.7.2\null }, \lk{corollary.14.7.20}{Corollary\nobreakspace 14.7.20\null }) while the initial fibres of a family in $\Norm^{\geq1}_{n,k}$ have no spatial-interior $0$-stratum, $\cK_k\subseteq\ArrayR{n}_k(1^n)\setminus\ArrayR{n}^{\geq1}_k(1^n)$ is a union of path components identified with $(\PastR{n}_k)_{\mathrm{atom}}$ via \lk{section*.1722}{Theorem\nobreakspace 14.5.11\null \nobreakspace\textup{{\textup  {(i)}}\null }}.

We verify that $\varepsilon\colon\cR_k\to\Mov^{\geq0}_{n,k}$ with shape evaluations $g_a$ (\lk{lemma.14.9.11}{Lemma\nobreakspace 14.9.11\null }) is a moving-slicing resolution (\lk{definition.14.6.22}{Definition\nobreakspace 14.6.22\null }) for the single index set $R_{\mathrm{at}}=\{\bullet\}$ with atomic component union $\cK_k$.
Let $a=(x,P_0\preceq\cdots\preceq P_q)$ be a positive-root cell over $\Delta^p$, and write $F_u=(e_0^*E_x)_u$ for $u\in\Delta^p$.
We work in a chart tuple of the grid lists of $x$ for which every $P_j$ is a fixed partition (\lk{section*.1880}{Lemma\nobreakspace 14.9.1\null \nobreakspace\textup{{\textup  {(ii)}}\null }}, \lk{section*.1883}{Lemma\nobreakspace 14.9.2\null \nobreakspace\textup{{\textup  {(i)}}\null }}).
Every $P_j$ is then presented by a fixed tree with strong separators, which is transverse for every $F_u$ (\lk{section*.1838}{Lemma\nobreakspace 14.8.20\null \nobreakspace\textup{{\textup  {(iv)}}\null }}).
The types of the leaves of such a tree are locally constant in $u$ (\lk{section*.1804}{Proposition\nobreakspace 14.8.6\null \nobreakspace\textup{{\textup  {(i)}}\null }}), so they are constant on $\Delta^p$.
\begin{enumerate}[label=\textup{(\alph*)}]
  \item Conditions~\lk{section*.1758}{\textup{{\textup  {(1)}}\null }}--\lk{section*.1759}{\textup{{\textup  {(2)}}\null }} of \lk{definition.14.6.22}{Definition\nobreakspace 14.6.22\null } hold by \lk{lemma.14.9.11}{Lemma\nobreakspace 14.9.11\null }\lk{section*.1902}{\textup{{\textup  {(i)}}\null }}--\lk{section*.1904}{\textup{{\textup  {(iii)}}\null }}.
  \item For~\lk{section*.1760}{\textup{{\textup  {(3)}}\null }}, define the leaf typing (\lk{definition.14.6.20}{Definition\nobreakspace 14.6.20\null }) by declaring a leaf $C\in P_q$ to be a \emph{lower leaf} if the restrictions $F_u\|_C$ are vertex-free and \emph{atomic} if they are intrinsic normal cones; completeness of $P_q$ (\lk{definition.14.8.1}{Definition\nobreakspace 14.8.1\null }) makes these exclusive and exhaustive.

    Let $C\in V_a$, and let $R$ be a full-dimensional block of the seed grid $G_{P_q}(C)$.
    It is a union of lower leaves, and the separators of a transverse tree avoid the $0$-skeleton (\lk{section*.1768}{Lemma\nobreakspace 14.7.9\null \nobreakspace\textup{{\textup  {(iii)}}\null }}), so no $F_u$ has a $0$-stratum in the interior of $R$.
    Since $e_0^*(E_x\|_R)$ has the same relative spatial dimensions as its fibres (\lk{section*.1556}{Proposition\nobreakspace 13.10.1\null \nobreakspace\textup{{\textup  {(i)}}\null }}), $E_x\|_R$ has threshold $1$ (\lk{section*.1567}{Lemma\nobreakspace 13.10.6\null \nobreakspace\textup{{\textup  {(ii)}}\null }}).
    For $J\neq\varnothing$, the face thresholds $r_J$ for $r=0$ and $r=1$ agree (\lk{notation.13.6.5}{Notation\nobreakspace 13.6.5\null }).
    Hence the moving arrays of \lk{section*.1905}{Lemma\nobreakspace 14.9.11\null \nobreakspace\textup{{\textup  {(iv)}}\null }} for strictly increasing multisimplices $t$ in $G_{P_q}(C)$ belong to $\Mov^{\geq1}_{n,k}$, and $g_a$ takes values in $\ArrayR{n}^{\geq1}_k$ on $G_{P_q}(C)$.
    A multisimplex of the boundary seed union $B_a$ is constant in some direction, so its evaluation factors through an index $m$ with some $m_i=0$, where $\ArrayR{n}^{\geq1}_k(m)\simeq\ArrayR{n}_k(m)$.
    Thus $g_a|_{\abs{\Delta^p}\times S_a}$ factors through $\ArrayR{n}^{\geq1}_k\to\ArrayR{n}_k$.

    For every atomic leaf $C\in P_q$, \lk{section*.1795}{Proposition\nobreakspace 14.7.21\null \nobreakspace\textup{{\textup  {(ii)}}\null }} and \lk{section*.1906}{Lemma\nobreakspace 14.9.11\null \nobreakspace\textup{{\textup  {(v)}}\null }} give $g_a(-,\Box_C)\simeq\psi_n\abs{E_x\|_C}\in\cK_k$.
    Over $\Mov^{\geq1}_{n,k}$, the spatial-interior strata of the $F_u$ have dimension at least $1$, so every leaf is lower.
    For $x\in(\Mov^{\mathrm{cone}}_{n,k})_p\subseteq\Mov^{\geq0}_{n,k}(1^n)_p$ with moving root rectangle $D_x$, every $F_u$ is an intrinsic normal cone, because the type of the uncut partition is constant on $\Delta^p$.
    The constant uncut chain $x\mapsto(x,\{D_x\}\preceq\cdots\preceq\{D_x\})$ therefore gives the required simplicial section over $\Mov^{\mathrm{cone}}_{n,k}$.
  \item For~\lk{section*.1761}{\textup{{\textup  {(4)}}\null }}, let $q\geq1$.
    If a leaf $L\in P_q$ is contained in a lower leaf $C\in P_{q-1}$, then every spatial-interior stratum of $F_u\|_L$ is open in a stratum of $F_u\|_C$ of the same dimension, so $L$ is lower.

    Let $C\in P_{q-1}$ be an atomic leaf, and let $T$ and $T'$ be fixed trees with strong separators presenting $P_{q-1}$ and $P_q$.
    Every separator of the clipped tree $T'|_C$ (\lk{construction.14.6.3}{Construction\nobreakspace 14.6.3\null }) lies in a separator of $T'$ with the same coordinate and level, so it is transverse for every $F_u$ by \lk{lemma.14.7.6}{Lemma\nobreakspace 14.7.6\null }.
    Grafting $T'|_C$ onto the leaf $C$ of $T$ therefore gives a transverse tree.
    Its nodes in $C$ are unions of leaves in $P_q$, because $P_{q-1}\preceq P_q$.
    At each cut of a conical node in coordinate $i$, \lk{lemma.14.8.3}{Lemma\nobreakspace 14.8.3\null } and \lk{lemma.14.7.18}{Lemma\nobreakspace 14.7.18\null } show that one child is again an intrinsic normal cone and that the spatial-interior strata of the other child have dimension at least $n-i+1$.
    Since types are constant on $\Delta^p$, the conical child is the same for every $u$.
    This gives a clipped slicing branch $C=N_0\supset\cdots\supset N_s$ cut in coordinates $i_1,\ldots,i_s$ with sibling complements $N'_{j+1}=\overline{N_j\setminus N_{j+1}}$, such that $N_s\in P_q$ is atomic.
    All leaves contained in a complement $N'_{j+1}$ are lower, so $N'_{j+1}\in V_a$, and by \lk{lemma.14.9.12}{Lemma\nobreakspace 14.9.12\null } and \lk{section*.1906}{Lemma\nobreakspace 14.9.11\null \nobreakspace\textup{{\textup  {(v)}}\null }},
    \[
      g_a(-,\Box_{N'_{j+1}})\in\ArrayR{n}^{\geq n-i_{j+1}+1}_k(1^n).
    \]
    A morphism between positive-root cells that fixes the terminal partition retains whole leaves and pulls back their families, so it preserves lower and atomic leaf types.
\end{enumerate}
The functor $\Mov^{\geq0}_{n,k}$ with $\psi_n$ is as in \lk{hypothesis.14.6.16}{Hypothesis\nobreakspace 14.6.16\null } (\lk{proposition.14.4.16}{Proposition\nobreakspace 14.4.16\null }, \lk{construction.14.4.21}{Construction\nobreakspace 14.4.21\null }), and by \lk{section*.1722}{Theorem\nobreakspace 14.5.11\null \nobreakspace\textup{{\textup  {(i)}}\null }}, the attaching map of $(\PastR{n}_k)_{\mathrm{atom}}\simeq\cK_k$ in \lk{lemma.14.6.10}{Lemma\nobreakspace 14.6.10\null } is $\partial_{\mathrm{atom}}$.
By \lk{proposition.14.6.23}{Proposition\nobreakspace 14.6.23\null }, the evaluation morphism
\[
  \ev_k\colon N_n\bigl(\ArrayR{n-1}_k[\partial_{\mathrm{atom}}]\bigr)\xrightarrow{\;\simeq\;}\ArrayR{n}_k
\]
is an equivalence in $\Seg_n$.
Since $\ArrayR{n-1}_k[\partial_{\mathrm{atom}}]\in\Free_n$ (\lk{definition.2.1.2}{Definition\nobreakspace 2.1.2\null }, \lk{definition.2.1.5}{Definition\nobreakspace 2.1.5\null }), full faithfulness of $N_n$ (\lk{theorem.A.3.6}{Theorem\nobreakspace A.3.6\null }) lifts $\ArrayR{n}_\bullet$ to $\Delta^{\op}\to\Free_n$ and identifies $\Gen_n(\ArrayR{n}_k)$ with $(\PastR{n}_k)_{\mathrm{atom}}$ (\lk{notation.2.6.4}{Notation\nobreakspace 2.6.4\null }), proving~\lk{section*.1909}{\textup{{\textup  {(i)}}\null }}.

\emph{Assertion~\lk{section*.1910}{\textup{{\textup  {(ii)}}\null }}.}
Let $\alpha\colon[\ell]\to[k]$ satisfy $\alpha(0)=0$, and let $g=\alpha^*\colon\ArrayR{n-1}_k\inertto\ArrayR{n-1}_\ell$ be the given inert functor.
Base change along $\alpha$ preserves $e_0^*$, so it restricts to a map $u\colon(\PastR{n}_k)_{\mathrm{atom}}\to(\PastR{n}_\ell)_{\mathrm{atom}}$.
Naturality of boundary restriction (\lk{theorem.14.5.11}{Theorem\nobreakspace 14.5.11\null }) gives a homotopy $\partial_{\mathrm{atom}}\circ u\simeq\Map(\partial c_n,g)\circ\partial_{\mathrm{atom}}$.
Under the equivalences $\ev_k$ and $\ev_\ell$, the functor $\alpha^*\colon\ArrayR{n}_k\to\ArrayR{n}_\ell$ restricts to $g$ on the base and to $u$ on the attached cells with this homotopy on their boundaries, so it is the functor induced on the pushouts of \lk{definition.2.1.1}{Definition\nobreakspace 2.1.1\null }.
By \lk{section*.94}{Lemma\nobreakspace 1.2.17\null \nobreakspace\textup{{\textup  {(ii)}}\null }} and \lk{theorem.2.3.25}{Theorem\nobreakspace 2.3.25\null }, $\alpha^*\colon\ArrayR{n}_k\inertto\ArrayR{n}_\ell$ is inert.
\end{proof}

\needspace{8\baselineskip}
\begin{theorem}[The Free Generation Theorem]
\label{thm:arrgen-free-generation}
For every $n,k\geq0$, the array $\ArrayR{n}_k$ (\lk{definition.14.5.5}{Definition\nobreakspace 14.5.5\null }) lies in the essential image of $N_n\colon\Free_n\hookrightarrow\Seg_n$ (\lk{theorem.A.3.6}{Theorem\nobreakspace A.3.6\null }, \lk{definition.2.1.5}{Definition\nobreakspace 2.1.5\null }).
For $n\geq1$, the atomic boundary map $\partial_{\mathrm{atom}}\colon(\PastR{n}_k)_{\mathrm{atom}}\to\Map(\partial c_n,\ArrayR{n-1}_k)$ (\lk{theorem.14.5.11}{Theorem\nobreakspace 14.5.11\null }, \lk{definition.14.7.3}{Definition\nobreakspace 14.7.3\null }) induces an equivalence in $\Seg_n$,
\[
  N_n\bigl(\ArrayR{n-1}_k[\partial_{\mathrm{atom}}]\bigr)\xrightarrow{\;\simeq\;}\ArrayR{n}_k,
\]
under which the top generator map $\Gen_n(\ArrayR{n}_k)\to\Map(c_n,\ArrayR{n}_k)\simeq\PastR{n}_k$ (\lk{notation.2.6.4}{Notation\nobreakspace 2.6.4\null }) identifies $\Gen_n(\ArrayR{n}_k)$ with the space of atomic families $(\PastR{n}_k)_{\mathrm{atom}}\subseteq\PastR{n}_k$.
For every $\alpha\colon[\ell]\to[k]$ in $\Delta$ with $\alpha(0)=0$, the induced functor between the corresponding free categories is inert (\lk{definition.1.2.11}{Definition\nobreakspace 1.2.11\null }).
\end{theorem}
\begin{proof}[prf:arrgen-free-generation]
We prove the assertions simultaneously by induction on $n\geq0$.
For $n=0$, we have $\ArrayR{0}_k=\{\bullet\}\in\Free_0=\Spa$, and every map of spaces is inert (\lk{section*.95}{Lemma\nobreakspace 1.2.17\null \nobreakspace\textup{{\textup  {(iii)}}\null }}).
For $n\geq1$, the induction step is \lk{lemma.14.9.13}{Lemma\nobreakspace 14.9.13\null }.
\end{proof}

\needspace{7\baselineskip}
\begin{notation}[Arrays as free categories]
\label{not:arrgen-free-arrays}
By \lk{theorem.14.9.14}{Theorem\nobreakspace 14.9.14\null } and full faithfulness of $N_n\colon\Free_n\hookrightarrow\Seg_n$ (\lk{theorem.A.3.6}{Theorem\nobreakspace A.3.6\null }), for every $n,k\geq0$ we also write $\ArrayR{n}_k\in\Free_n$ for the free $(\infty,n)$-category whose nerve is $\ArrayR{n}_k$ (with $\ArrayR{0}_k=\{\bullet\}\in\Free_0$), so that $\ArrayR{n-1}_k[\partial_{\mathrm{atom}}]\xrightarrow{\simeq}\ArrayR{n}_k$ in $\Free_n$ for $n\geq1$.
\end{notation}

\begin{proposition}[Initial-vertex-preserving directed operators are inert]
\label{prop:arrgen-inert-directed-operators}
Let $n\geq0$.
For every $\alpha\colon[\ell]\to[k]$ in $\Delta$ satisfying $\alpha(0)=0$, the induced functor $\alpha^*\colon\ArrayR{n}_k\inertto\ArrayR{n}_\ell$ in $\Free_n$ (\lk{notation.14.9.15}{Notation\nobreakspace 14.9.15\null }) is inert (\lk{definition.1.2.11}{Definition\nobreakspace 1.2.11\null }).
\end{proposition}
\begin{proof}[prf:arrgen-inert-directed-operators]
This is the inertness assertion of \lk{theorem.14.9.14}{Theorem\nobreakspace 14.9.14\null }.
\end{proof}

\begin{corollary}[Truncations and generators of arrays]
\label{cor:arrgen-generators}
Let $n,k\geq0$, with the notation of \lk{notation.14.9.15}{Notation\nobreakspace 14.9.15\null }.
\begin{enumerate}[label=\textup{(\roman*)}]
  \item\ilb{item:arrgen-free-generation-truncations-agree}
    For every $0\leq j\leq n$, the truncation equivalences $\tau_n,\ldots,\tau_{j+1}$ of \lk{section*.1723}{Theorem\nobreakspace 14.5.11\null \nobreakspace\textup{{\textup  {(ii)}}\null }} induce an equivalence
    \[
      \bigl(\ArrayR{n}_\bullet\bigr)_{\leq j}\simeq\ArrayR{j}_\bullet
      \qquad\text{in }\Fun\bigl(\Delta^{\op},\Catn{j}\bigr)
    \]
    across all directed operators (including $d_0$).
  \item\ilb{item:arrgen-generators-top-spaces}
    We have $\Gen_0(\ArrayR{n}_k)\simeq\{\bullet\}$, and for every $1\leq j\leq n$ we have
    \[
      \Gen_j\bigl(\ArrayR{n}_k\bigr)\simeq\Gen_j\bigl(\ArrayR{j}_k\bigr)\simeq\bigl(\PastR{j}_k\bigr)_{\mathrm{atom}}.
    \]
\end{enumerate}
\end{corollary}
\begin{proof}[prf:arrgen-generators]
\emph{Assertion~\lk{section*.1914}{\textup{{\textup  {(i)}}\null }}.}
For every $1\leq m\leq n$, \lk{section*.54}{Proposition\nobreakspace 1.1.24\null \nobreakspace\textup{{\textup  {(i)}}\null }}, \lk{theorem.14.9.14}{Theorem\nobreakspace 14.9.14\null }, and $\tau_m$ (\lk{section*.1723}{Theorem\nobreakspace 14.5.11\null \nobreakspace\textup{{\textup  {(ii)}}\null }}) yield equivalences in $\Fun(\Delta^{\op},\Seg_{m-1})$ across all directed operators (including $d_0$):
\[
  N_{m-1}\bigl((\ArrayR{m}_\bullet)_{\leq m-1}\bigr)
  \simeq\bigl(N_m\ArrayR{m}_\bullet\bigr)(-,0)
  \simeq\ArrayR{m-1}_\bullet
  \simeq N_{m-1}\ArrayR{m-1}_\bullet.
\]
Full faithfulness of $N_{m-1}$ (\lk{theorem.A.3.6}{Theorem\nobreakspace A.3.6\null }) and composition of truncations (\lk{section*.54}{Proposition\nobreakspace 1.1.24\null \nobreakspace\textup{{\textup  {(i)}}\null }}) iterate this down to every $0\leq j\leq n$, giving $(\ArrayR{n}_\bullet)_{\leq j}\simeq\ArrayR{j}_\bullet$ in $\Fun(\Delta^{\op},\Catn{j})$.

\emph{Assertion~\lk{section*.1915}{\textup{{\textup  {(ii)}}\null }}.}
By~\lk{section*.1914}{\textup{{\textup  {(i)}}\null }}, \lk{corollary.2.4.1}{Corollary\nobreakspace 2.4.1\null }, and \lk{notation.2.6.4}{Notation\nobreakspace 2.6.4\null }, there is an equivalence $\Gen(\ArrayR{n}_k)_{\leq j}\simeq\Gen(\ArrayR{j}_k)$.
Its top generator space is $\{\bullet\}$ for $j=0$ and $(\PastR{j}_k)_{\mathrm{atom}}$ for $1\leq j\leq n$ by \lk{theorem.14.9.14}{Theorem\nobreakspace 14.9.14\null }.
\end{proof}

\endgroup 
\begingroup 
\nn{}

\chapter{Cones and the Compact Moduli Theorem}\label{chap:cmod-compact-moduli}

The Compact Moduli Theorem identifies compact pasting diagrams with molecules: $\mol\colon\PastR{n}\xrightarrow{\simeq}\Mol_n$ is an equivalence of complete Segal spaces (\lk{theorem.15.4.2}{Theorem\nobreakspace 15.4.2\null }).
By the Free Generation Theorem (\lk{theorem.14.9.14}{Theorem\nobreakspace 14.9.14\null }) and Cofree Recognition (\lk{theorem.9.3.9}{Theorem\nobreakspace 9.3.9\null }), it remains to show that every face $d_0\colon\ArrayR{n}_k\to\ArrayR{n}_{k-1}$ is cofree (\lk{corollary.15.4.4}{Corollary\nobreakspace 15.4.4\null }).
This follows from the Cone Classification, the equivalence $(\partial,d_0)\colon\Gen_n(\ArrayR{n}_k)\xrightarrow{\simeq}\partial\PastR{n}_k\times_{\partial\PastR{n}_{k-1}}\PastR{n}_{k-1}$ (\lk{theorem.15.3.18}{Theorem\nobreakspace 15.3.18\null }).
Its geometric input is \lk{theorem.15.2.33}{Theorem\nobreakspace 15.2.33\null }: every atomic normal radial family $E$ is isomorphic, by a face-preserving stratified PL isomorphism fixing the outer boundary, to the radial reference $\RadRef_k(\pi_k^{\mathrm{rad}}(E))$ built from its boundary profile and its $d_0$-tail.
Arrays are built from normal families, while \lk{theorem.15.2.33}{Theorem\nobreakspace 15.2.33\null } concerns normal radial families.
Collar changes identify the two: $\abs{\Norm_{n,k}}\simeq\abs{\Rad_{n,k}}$ over $\abs{\ProfOp_{n,k}}$ (\lk{theorem.15.1.48}{Theorem\nobreakspace 15.1.48\null }).

Radial collars make it possible to shrink a cone transport by homogeneous rescaling.
Product collars give the collars used in gluing arrays.
The collar comparison relates these constructions (\lk{theorem.15.1.48}{Theorem\nobreakspace 15.1.48\null }).

This chapter relies on \lk{section.A.1}{Section\nobreakspace A.1\null }, \lk{section.A.3}{Section\nobreakspace A.3\null }, \lk{section.A.9}{Section\nobreakspace A.9\null }, and \lk{section.A.11}{Section\nobreakspace A.11\null } of the literature appendix.

\section{Normal radial families and collar comparison}\label{sec:cmod-radial-zero-tail}

For every $k\geq0$ and every map $X\to\ProfOp_{n,k}$, collar changes induce mutually inverse equivalences $\abs{X\times_{\ProfOp_{n,k}}\Norm_{n,k}}\simeq\abs{X\times_{\ProfOp_{n,k}}\Rad_{n,k}}$ over $\abs{X}$ (\lk{theorem.15.1.48}{Theorem\nobreakspace 15.1.48\null }).

\begin{convention}[The cube]
\label{conv:cmod-cube}
Let $n\geq0$.
When $n=0$, set $D^0=\{0\}$ and $r(0)=0$.
For $n\geq1$, write $D^n=[-1,1]^n$ with its cubical face stratification and $r(x)=\norm{x}_\infty$.
Write $\mathring D^n=(-1,1)^n$ for the interior.
We also use $r$ as a coordinate: $\{a\leq r\leq b\}$ denotes $\{x\in D^n:a\leq\norm{x}_\infty\leq b\}$, and a function of $(r,T,q,u)$ is evaluated at $r=\norm{x}_\infty$.
For $k\geq0$, write $\tau=T_1$ on $\Delta^k$ (\lk{convention.13.4.3}{Convention\nobreakspace 13.4.3\null }), with $\tau=0$ when $k=0$.
\end{convention}

\begin{definition}[Radius functions]
\label{def:cmod-radius-function}
Let $k,p\geq0$, let $r_0\in(0,1)$, and let $K$ be a parameter polytope (\lk{definition.11.2.39}{Definition\nobreakspace 11.2.39\null }).
A \emph{radius function} is a PL map
\[
  h\colon[r_0,1]\times\Delta^k\times\Delta^p\times K\longrightarrow[0,1]
\]
such that $r\leq h(r,T,q,u)\leq1$ for every $(r,T,q,u)\in[r_0,1]\times\Delta^k\times\Delta^p\times K$.
\end{definition}

\begin{construction}[Interval and radial stretches]
\label{con:cmod-interval-stretch}
Let $0<\beta<r_0<1$, and let $\operatorname{Ivl}_{a,b}$ be the interval change of \lk{construction.13.5.17}{Construction\nobreakspace 13.5.17\null } (\lk{lemma.13.5.18}{Lemma\nobreakspace 13.5.18\null }).
For $r_0\leq r\leq h\leq1$, let $\psi_{r,h}\colon[-r,r]\to[-h,h]$ be the odd map equal to $\id$ on $[-\beta h,\beta h]$ and given on $[\beta h,r]$ by
\[
  \psi_{r,h}(v)=\beta h+\operatorname{Ivl}_{r-\beta h,(1-\beta)h}(v-\beta h).
\]
Define the \emph{radial stretch} $\operatorname{str}_{r,h}\colon[-r,r]^n\to[-h,h]^n$ by
\[
  \operatorname{str}_{r,h}(x)=\bigl(\psi_{r,h}(x_1),\ldots,\psi_{r,h}(x_n)\bigr).
\]
\end{construction}

\begin{lemma}[Interval stretches are PL homeomorphisms preserving sup-norm spheres]
\label{lem:cmod-interval-stretch}
Keep $0<\beta<r_0<1$, $\psi_{r,h}$, and $\operatorname{str}_{r,h}$ of \lk{construction.15.1.3}{Construction\nobreakspace 15.1.3\null }.
\begin{enumerate}[label=\textup{(\roman*)}]
  \item\ilb{item:cmod-interval-stretch-stretching-inverse} For $r_0\leq r\leq h\leq1$, the map $\psi_{r,h}$ is an odd strictly increasing PL homeomorphism $[-r,r]\xrightarrow{\cong}[-h,h]$, whose inverse equals $\id$ on $[-\beta h,\beta h]$ and is given on $[\beta h,h]$ by
  \[
    \psi_{r,h}^{-1}(w)=\beta h+\operatorname{Ivl}_{(1-\beta)h,r-\beta h}(w-\beta h).
  \]
  \item\ilb{item:cmod-interval-stretch-joint-piecewise-linearity-stretching} The maps $(r,h,v)\mapsto\psi_{r,h}(v)$ and $(r,h,w)\mapsto\psi_{r,h}^{-1}(w)$ are PL on $\{r_0\leq r\leq h\leq1,\ \abs{v}\leq r\}$ and $\{r_0\leq r\leq h\leq1,\ \abs{w}\leq h\}$, respectively.
  \item\ilb{item:cmod-interval-stretch-radial-stretching-boundary-values} For $r_0\leq r\leq1$, $\operatorname{str}_{r,r}=\id$.
  For $r_0\leq r\leq h\leq1$ and $x\in\R^n$ with $\norm{x}_\infty=r$, $\norm{\operatorname{str}_{r,h}(x)}_\infty=h$; in particular, $\operatorname{str}_{r,1}(x)\in\partial D^n$.
\end{enumerate}
\end{lemma}
\begin{proof}[prf:cmod-interval-stretch]
\emph{Assertions~\lk{section*.1917}{\textup{{\textup  {(i)}}\null }}--\lk{section*.1918}{\textup{{\textup  {(ii)}}\null }}.}
Let $r_0\leq r\leq h\leq1$.
The inequalities $\beta h\leq\beta<r_0\leq r\leq h$ give
\[
  1\leq\frac{(1-\beta)h}{r-\beta h}
  \leq\frac{1-\beta}{r_0-\beta}.
\]
Since $\operatorname{Ivl}_{r-\beta h,(1-\beta)h}$ is a strictly increasing homeomorphism $[0,r-\beta h]\xrightarrow{\cong}[0,(1-\beta)h]$ (\lk{lemma.13.5.18}{Lemma\nobreakspace 13.5.18\null }), the map $\psi_{r,h}$ is an odd strictly increasing homeomorphism $[-r,r]\xrightarrow{\cong}[-h,h]$.
Its inverse is given by the asserted formula because $\operatorname{Ivl}_{(1-\beta)h,r-\beta h}=(\operatorname{Ivl}_{r-\beta h,(1-\beta)h})^{-1}$.

Fix an integer $N\geq(1-\beta)/(r_0-\beta)$.
By the ratio bound, the linear map
\[
  (r,h,v)\longmapsto\bigl(r-\beta h,\;(1-\beta)h,\;v-\beta h\bigr)
\]
carries $\{r_0\leq r\leq h\leq1,\ \beta h\leq v\leq r\}$ into the bounded-ratio cone
\[
  \bigl\{(a,b,u):a/N\leq b\leq Na,\ 0\leq u\leq a\bigr\}.
\]
Hence, by \lk{section*.1498}{Lemma\nobreakspace 13.5.18\null \nobreakspace\textup{{\textup  {(i)}}\null }}, the map $(r,h,v)\mapsto\psi_{r,h}(v)$ is PL on $\{r_0\leq r\leq h\leq1,\ \beta h\leq v\leq r\}$.
It equals $v$ on $\{v=\beta h\}$ because $\operatorname{Ivl}_{a,b}(0)=0$.
Gluing with $\id$ on $\{\abs{v}\leq\beta h\}$ and extending oddly in $v$ shows that $(r,h,v)\mapsto\psi_{r,h}(v)$ is PL on $\{r_0\leq r\leq h\leq1,\ \abs{v}\leq r\}$.
The joint map $(r,h,v)\mapsto(r,h,\psi_{r,h}(v))$ is thus a PL continuous bijection from $\{r_0\leq r\leq h\leq1,\ \abs v\leq r\}$ onto $\{r_0\leq r\leq h\leq1,\ \abs w\leq h\}$.
These are compact polyhedra, so the joint map is a homeomorphism and its inverse is PL (\lk{section*.1247}{Lemma\nobreakspace 11.1.17\null \nobreakspace\textup{{\textup  {(i)}}\null }}).

\emph{Assertion~\lk{section*.1919}{\textup{{\textup  {(iii)}}\null }}.}
Since $\operatorname{Ivl}_{a,a}=\id_{[0,a]}$, we have $\psi_{r,r}=\id$, and hence $\operatorname{str}_{r,r}=\id$.
If $\norm{x}_\infty=r$, then $\abs{x_j}\leq r$ for every $1\leq j\leq n$, with equality for some $i$; by~\lk{section*.1917}{\textup{{\textup  {(i)}}\null }}, $\abs{\psi_{r,h}(x_j)}\leq h$ for every $j$ with equality for $i$, so $\norm{\operatorname{str}_{r,h}(x)}_\infty=h$.
\end{proof}

For $0<r<r_0$, we set $\psi_{r,r}=\id_{[-r,r]}$ and $\operatorname{str}_{r,r}=\id_{[-r,r]^n}$; by \lk{section*.1919}{Lemma\nobreakspace 15.1.4\null \nobreakspace\textup{{\textup  {(iii)}}\null }}, this agrees with $\psi_{r,r}=\id$ and $\operatorname{str}_{r,r}=\id$ for $r\geq r_0$.

\begin{construction}[Collar sampling maps]
\label{con:cmod-sampling-map}
Let $k,p\geq0$, let $0<\beta<r_0<1$, let $K$ be a parameter polytope (\lk{definition.11.2.39}{Definition\nobreakspace 11.2.39\null }), and let $h$ be a radius function (\lk{definition.15.1.2}{Definition\nobreakspace 15.1.2\null }).
Using \lk{construction.15.1.3}{Construction\nobreakspace 15.1.3\null } and \lk{notation.11.1.32}{Notation\nobreakspace 11.1.32\null }, the \emph{sampling map} of $h$ is
\begin{equations*}[c]
  \Phi_h\colon\{r_0\leq r\leq1\}\times\DSt{k}\times\Delta^p\times K
  \longrightarrow\partial D^n\times\Delta^k\times\Delta^p,\\
  \Phi_h(x,T,q,u)=\bigl(\operatorname{str}_{r,s}(x)/s,\;\Trunc_s(T)/s,\;\samp_s(q)\bigr),
\end{equations*}
where $s=h(r,T,q,u)$.
By \lk{section*.1919}{Lemma\nobreakspace 15.1.4\null \nobreakspace\textup{{\textup  {(iii)}}\null }}, the spatial coordinate lies in $\partial D^n$.
By \lk{section*.1262}{Lemma\nobreakspace 11.1.33\null \nobreakspace\textup{{\textup  {(v)}}\null }}, $\Trunc_s(T)/s$ lies in $\Delta^k$.
The same normalization gives $\samp_s(q)\in\Delta^p$.
For $0<r\leq1$, the radial specialization $s=r$ defines the \emph{radial sampling map}
\[
  \Phi_r\colon\{0<r\leq1\}\times\DSt{k}\times\Delta^p
  \longrightarrow\partial D^n\times\Delta^k\times\Delta^p,
  \qquad
  \Phi_r(x,T,q)=\bigl(x/r,\;\Trunc_r(T)/r,\;\samp_r(q)\bigr).
\]
\end{construction}

\begin{convention}[Dimension zero]
\label{conv:cmod-dimension-zero}
For $n=0$, the boundary $\partial D^0$ and the set $\{0<r\leq1\}$ are empty.
For every $k\geq0$ and every parameter polytope $P$, we put
\[
  \partial_{\mathrm{mk}}(\bullet)=\Ang(\bullet)=\varnothing
\]
for the unique profile $\bullet\in\ProfOp_{0,k}(P)$ (\lk{definition.13.8.14}{Definition\nobreakspace 13.8.14\null }), and we call every $\delta\in(0,1)$ a common collar width of $\bullet$ and a collar width of the unique element of $\Norm_{0,k}(P)$ (\lk{definition.13.8.7}{Definition\nobreakspace 13.8.7\null }).
Statements about partitions and maps on $\{0<r\leq1\}$ are vacuous for $n=0$, and their proofs assume $n\geq1$.
\end{convention}

\begin{construction}[The $h$-collar]
\label{con:cmod-radius-collars}
Let $k,p\geq0$, let $K$ be a parameter polytope (\lk{definition.11.2.39}{Definition\nobreakspace 11.2.39\null }), let $B=(B_J^\epsilon)_{(J,\epsilon)\in\mathcal F_n}\in\ProfOp_{n,k,p}$ (\lk{definition.13.8.14}{Definition\nobreakspace 13.8.14\null }), and choose $0<\beta'<\beta<r_0<1$ such that $1-\beta'$ is a common collar width of $B$ (\lk{lemma.13.8.15}{Lemma\nobreakspace 13.8.15\null }, \lk{convention.15.1.6}{Convention\nobreakspace 15.1.6\null }).
For a radius function $h$ (\lk{definition.15.1.2}{Definition\nobreakspace 15.1.2\null }), the \emph{$h$-collar} $\Col_h(B)$ is the partition of $\{r_0\leq r\leq1\}\times\DSt{k}\times\Delta^p\times K$ defined as follows, using \lk{construction.15.1.5}{Construction\nobreakspace 15.1.5\null } and \lk{construction.13.12.1}{Construction\nobreakspace 13.12.1\null }\lk{section*.1617}{\textup{{\textup  {(1)}}\null }},\lk{section*.1619}{\textup{{\textup  {(3)}}\null }}:
\begin{enumerate}[label=\textup{(\arabic*)}]
  \item on $\{r=1\}$, it equals $\partial_{\mathrm{mk}}(B)\times K$;
  \item on $\{r_0\leq r<1\}$, its pieces are the rowwise connected components of the sets $\Phi_h^{-1}(U)$ for $U\in\Ang(B)$.
\end{enumerate}
The \emph{radial collar} $\Col_r(B)$ is the partition of $\{0<r\leq1\}\times\DSt{k}\times\Delta^p$ that equals $\partial_{\mathrm{mk}}(B)$ on $\{r=1\}$ and consists, on $\{0<r<1\}$, of the rowwise connected components of the sets $\Phi_r^{-1}(U)$ for $U\in\Ang(B)$.
For $h=1$, $\Col_1(B)$ is the \emph{product collar}.
\end{construction}

By \lk{lemma.15.1.31}{Lemma\nobreakspace 15.1.31\null }, $\Col_h(B)$ does not depend on the choice of $(\beta',\beta)$, which we omit from the notation.

\begin{definition}[Normal radial families]
\label{def:cmod-normal-radial-families}
Let $k,p\geq0$, and let $K$ be a parameter polytope (\lk{definition.11.2.39}{Definition\nobreakspace 11.2.39\null }).
For $n\geq1$, a \emph{normal radial family} is a substratification $E$ of $D^n\times\DSt{k}\times\Delta^p\times K$, relative to cubical faces times rows, with the following properties:
\begin{enumerate}[label=\textup{(\arabic*)}]
  \item\ilb{item:cmod-normal-radial-families-open-skeleton-submersion-interior} $E^\circ$ is flagged-stratified on $\mathring D^n\times\DSt{k}\times\Delta^p\times K$ (\lk{definition.13.2.25}{Definition\nobreakspace 13.2.25\null });
  \item\ilb{item:cmod-normal-radial-families-collar-near-physical-boundary} there exist $r_E\in(0,1)$ and $B\in\ProfOp_{n,k,p}$ (\lk{definition.13.8.14}{Definition\nobreakspace 13.8.14\null }) such that $E=\Col_r(B)\times K$ on $\{r\geq r_E\}$ (\lk{construction.15.1.7}{Construction\nobreakspace 15.1.7\null }).
\end{enumerate}
We call $r_E$ a \emph{radial collar radius} of $E$ and write $\partial E=B$.
For $n=0$, the only normal radial family is the unique element $E\in\Norm_{0,k}(\Delta^p\times K)$ (\lk{definition.13.8.7}{Definition\nobreakspace 13.8.7\null }), with $\partial E=\bullet$ and every $r_E\in(0,1)$ as a radial collar radius.
Write $\Rad_{n,k}(\Delta^p\times K)$ for the set of normal radial families, and put $\Rad_{n,k,p}=\Rad_{n,k}(\Delta^p)$ when $K=\{\bullet\}$.
\end{definition}

The profile $\partial E$ depends only on $E$, because $E|_{\{r=1\}}=\partial_{\mathrm{mk}}(\partial E)\times K$ and the pieces of $\partial_{\mathrm{mk}}(\partial E)$ in a closed face of $D^n$ are the pieces of the corresponding face family of $\partial E$.

\begin{lemma}[Radial collar radii are upward closed]
\label{lem:cmod-collar-radius-upward}
Let $k,p\geq0$, let $K$ be a parameter polytope (\lk{definition.11.2.39}{Definition\nobreakspace 11.2.39\null }), and let $\rho\in(0,1)$ be a radial collar radius of $E\in\Rad_{n,k}(\Delta^p\times K)$ (\lk{definition.15.1.8}{Definition\nobreakspace 15.1.8\null }).
Then every $\rho'\in[\rho,1)$ is also a radial collar radius of $E$.
\end{lemma}
\begin{proof}[prf:cmod-collar-radius-upward]
By transitivity of component pullbacks along inclusions (\lk{section*.1381}{Lemma\nobreakspace 13.3.3\null \nobreakspace\textup{{\textup  {(i)}}\null }}),
\begin{equations*}[rL]
  E|_{\{r\geq\rho'\}}
  &=\bigl(E|_{\{r\geq\rho\}}\bigr)\big|_{\{r\geq\rho'\}}\\
  &=\bigl((\Col_r(\partial E)\times K)|_{\{r\geq\rho\}}\bigr)\big|_{\{r\geq\rho'\}}
  =(\Col_r(\partial E)\times K)|_{\{r\geq\rho'\}},
\end{equations*}
so $\rho'$ is a radial collar radius of $E$.
\end{proof}

\begin{construction}[Radial atoms]
\label{con:cmod-radial-atom}
For $p\geq0$ and $B\in\ProfOp_{n,0,p}$ (\lk{definition.13.8.14}{Definition\nobreakspace 13.8.14\null }), the \emph{radial atom} $\operatorname{RAtom}(B)$ is the partition of $D^n\times\Delta^p$ that has the piece $\{0\}\times\Delta^p$ and equals $\Col_r(B)$ on $\{0<r\leq1\}$ (\lk{construction.15.1.7}{Construction\nobreakspace 15.1.7\null }).
\end{construction}

\begin{definition}[Face-marked abstract cones]
\label{def:cmod-radial-class}
A family $E_0\in\Norm_{n,0,0}\cup\Rad_{n,0,0}$ (\lk{definition.13.8.7}{Definition\nobreakspace 13.8.7\null }, \lk{definition.15.1.8}{Definition\nobreakspace 15.1.8\null }) is a \emph{face-marked abstract cone} if there exists a PL homeomorphism of $D^n$ preserving every closed face of $D^n$ and carrying the pieces of $\operatorname{RAtom}(\partial E_0)$ (\lk{construction.15.1.10}{Construction\nobreakspace 15.1.10\null }) onto those of $E_0$.
\end{definition}

\begin{definition}[Euclidean polyhedra]
\label{def:cmod-euclidean-polyhedron}
A \emph{Euclidean polyhedron} in $\R^d$ is a subspace $D\subseteq\R^d$ with the PL structure (\lk{definition.11.1.6}{Definition\nobreakspace 11.1.6\null }) of a locally finite triangulation of $D$ by affine simplices of $\R^d$.
\end{definition}

\begin{corollary}[Homogenization on locally finite domains]
\label{cor:cmod-homogeneous-lf}
Let $P$ be a polyhedron, let $h$, $w$, and $q$ be PL maps on $P$, and let $\widehat f\colon P\to\R^b$ be the homogeneous evaluation along $(h,w,q)$, with simplex or cone parameter (\lk{definition.13.4.29}{Definition\nobreakspace 13.4.29\null }).
Suppose every point of $P$ has a compact subpolyhedral neighbourhood $P_1$ such that $\widehat f|_{P_1}$ is the homogeneous evaluation along $(h,w,q)|_{P_1}$ of a map defined by bounded piecewise-affine data (\lk{definition.13.4.30}{Definition\nobreakspace 13.4.30\null }).
Then $\widehat f$ is PL.
In particular, suppose $h>0$ on $P$ and $f\colon D\to\R^b$ is a PL map on a Euclidean polyhedron $D\subseteq\R^a\times\R^{p+1}$ (\lk{definition.15.1.12}{Definition\nobreakspace 15.1.12\null }) such that, for every $z\in P$, $(w(z)/h(z),\samp_{h(z)}(q(z)))\in D$; then $\widehat f$ is PL.
The same holds for a cone parameter and a Euclidean polyhedron $D\subseteq\R^a\times\R^m$ when, for every $z\in P$, $(w(z)/h(z),q(z)/h(z))\in D$.
\end{corollary}
\begin{proof}[prf:cmod-homogeneous-lf]
PL regularity is local on compact subpolyhedral neighbourhoods (\lk{proposition.A.11.2}{Proposition\nobreakspace A.11.2\null }, \lk{proposition.A.11.13}{Proposition\nobreakspace A.11.13\null }), and on each such neighbourhood $P_1$, \lk{theorem.13.4.32}{Theorem\nobreakspace 13.4.32\null } shows that $\widehat f|_{P_1}$ is PL.
For the last two assertions, fix a triangulation of $D$ by affine simplices and a linear triangulation of $\R^b$.
By \lk{lemma.11.1.14}{Lemma\nobreakspace 11.1.14\null }, the triangulation of $D$ has a locally finite refinement on each simplex of which $f$ is affine.
The continuous sample map carries each compact subpolyhedral neighbourhood $P_1\subseteq P$ onto a compact subset of $D$, which meets only finitely many simplices $D_1,\ldots,D_N$ of this refinement (\lk{lemma.11.1.5}{Lemma\nobreakspace 11.1.5\null }).
These compact simplices and the restrictions $f|_{D_\beta}$ form bounded piecewise-affine data with $M=\max_\beta\max_{D_\beta}\norm{f}$ (\lk{definition.13.4.30}{Definition\nobreakspace 13.4.30\null }).
\end{proof}

\begin{construction}[Homogeneous sampling]
\label{con:cmod-homogeneous-sampling}
Keep the notation of \lk{notation.11.1.32}{Notation\nobreakspace 11.1.32\null }, let $\widehat B$ be a polyhedron, and let $h\colon\widehat B\to[0,1]$, $\omega\colon\widehat B\to\R^k$, and $q\colon\widehat B\to\Delta^p$ be PL maps.
The \emph{sample} of a subset $S\subseteq\R^n\times\Delta^k\times\Delta^p$ is
\[
  \widehat S=\bigl\{(x,z)\in\R^n\times\widehat B:h(z)>0,\ \bigl(x/h(z),\,\omega(z)/h(z),\,\samp_{h(z)}(q(z))\bigr)\in S\bigr\}.
\]
The \emph{scaled carrier} of $S$ is $\widehat S_0=\widehat S\cup(\{0\}\times h^{-1}(0))$, where $\{0\}\times h^{-1}(0)$ is the \emph{zero-mass locus}.
For a partition $\mathcal P$ of a subset of $\R^n\times\Delta^k\times\Delta^p$ and a partition $\mathcal Z$ of $\{0\}\times h^{-1}(0)$, the \emph{sampled partition} is
\[
  \widehat{\mathcal P}_{\mathcal Z}=\bigl\{\widehat S:S\in\mathcal P,\ \widehat S\neq\varnothing\bigr\}\cup\mathcal Z.
\]
\end{construction}

\begin{hypothesis}[Homogeneous inversion data]
\label{hyp:cmod-homogeneous-inv}
Keep the notation of \lk{notation.11.1.32}{Notation\nobreakspace 11.1.32\null }.
Let $\widehat B$ be a compact polyhedron, and let
\[
  h\colon\widehat B\longrightarrow[0,1],
  \qquad
  \omega\colon\widehat B\longrightarrow\R^k,
  \qquad
  q\colon\widehat B\longrightarrow\Delta^p
\]
be PL maps such that $\omega(z)/h(z)\in\Delta^k$ whenever $h(z)>0$ and $\omega(z)=0$ whenever $h(z)=0$.
Let $X,Y\subseteq\R^n\times\Delta^k\times\Delta^p$ be nonempty compact subpolyhedra, and let
\[
  F\colon X\xrightarrow{\;\cong\;}Y,
  \qquad
  F(y,Z,q')=\bigl(f(y,Z,q'),\,Z,\,q'\bigr),
\]
be a PL isomorphism over $\Delta^k\times\Delta^p$, with inverse $F^{-1}(y',Z,q')=(g(y',Z,q'),Z,q')$.
Let $\widehat X_0$ and $\widehat Y_0$ be the scaled carriers of $X$ and $Y$ (\lk{construction.15.1.14}{Construction\nobreakspace 15.1.14\null }).
Put $w(x,z)=(x,\omega(z))$ on $\R^n\times\widehat B$, and let $\widehat f\colon\widehat X_0\to\R^n$ and $\widehat g\colon\widehat Y_0\to\R^n$ be the homogeneous evaluations of $f$ and $g$ along $(h,w,q)$, with $h$ and $q$ pulled back from $\widehat B$ (\lk{definition.13.4.29}{Definition\nobreakspace 13.4.29\null }).
Put $\widehat F(x,z)=(\widehat f(x,z),z)$ on $\widehat X_0$ and $\widehat{F^{-1}}(x,z)=(\widehat g(x,z),z)$ on $\widehat Y_0$.
\end{hypothesis}

\begin{lemma}[Homogeneous inverses]
\label{lem:cmod-homogeneous-inv}
Assume \lk{hypothesis.15.1.15}{Hypothesis\nobreakspace 15.1.15\null }.
\begin{enumerate}[label=\textup{(\roman*)}]
  \item\ilb{item:cmod-homogeneous-inv-compactness-size-bounds-domains} $\widehat X_0$ and $\widehat Y_0$ are compact subpolyhedra of $\R^n\times\widehat B$; setting $R=\max_{(y,Z,q')\in X\cup Y}\norm{y}$, every $(x,z)\in\widehat X_0\cup\widehat Y_0$ satisfies $\norm{x}\leq R\,h(z)$.
  \item\ilb{item:cmod-homogeneous-inv-evaluation-preserves-inverse-isomorphisms} The maps $\widehat F\colon\widehat X_0\xrightarrow{\cong}\widehat Y_0$ and $\widehat{F^{-1}}\colon\widehat Y_0\xrightarrow{\cong}\widehat X_0$ are mutually inverse PL isomorphisms over $\widehat B$.
\end{enumerate}
\end{lemma}
\begin{proof}[prf:cmod-homogeneous-inv]
\emph{Assertion~\lk{section*.1925}{\textup{{\textup  {(i)}}\null }}.}
For $D\in\{X,Y\}$, coning a finite triangulation of $\{1\}\times D$ to the origin exhibits the closed cone
\[
  C(D)=\{(t,tu):0\leq t\leq1,\ u\in D\}
\]
as a compact, hence closed, subpolyhedron of $[0,1]\times\R^n\times\R^k\times\R^{p+1}$ (\lk{proposition.A.11.1}{Proposition\nobreakspace A.11.1\null }).
Put $R=\max_{(y,Z,q')\in X\cup Y}\norm y$.
On the compact polyhedron $[-R,R]^n\times\widehat B$, the map
\[
  \Lambda(x,z)=\bigl(h(z),\,x,\,\omega(z),\,\Trunc_{h(z)}(q(z))\bigr)
\]
is PL (\lk{notation.11.1.32}{Notation\nobreakspace 11.1.32\null }, \lk{proposition.A.11.2}{Proposition\nobreakspace A.11.2\null }).
For $h(z)>0$, membership $\Lambda(x,z)\in C(D)$ is the condition
\[
  \bigl(x/h(z),\,\omega(z)/h(z),\,\samp_{h(z)}(q(z))\bigr)\in D,
\]
which implies $\norm x\leq R\,h(z)\leq R$.
For $h(z)=0$, we have $\omega(z)=\Trunc_0(q(z))=0$, so $\Lambda(x,z)\in C(D)$ is equivalent to $x=0$.
Hence $\widehat D_0=\Lambda^{-1}(C(D))$ is a compact subpolyhedron of $[-R,R]^n\times\widehat B$ (\lk{lemma.11.1.24}{Lemma\nobreakspace 11.1.24\null }), and therefore of $\R^n\times\widehat B$ (\lk{section*.1248}{Lemma\nobreakspace 11.1.17\null \nobreakspace\textup{{\textup  {(ii)}}\null }}).

\emph{Assertion~\lk{section*.1926}{\textup{{\textup  {(ii)}}\null }}.}
Apply \lk{theorem.13.4.32}{Theorem\nobreakspace 13.4.32\null } on $\widehat X_0$ and $\widehat Y_0$, using finite triangulations of $X$ and $Y$ on which $f$ and $g$ are affine.
Over $h(z)>0$, the resulting PL maps are inverse by the inverse identities for $F$.
Over $h(z)=0$, both fibres are $\{(0,z)\}$, so the maps are inverse there.
\end{proof}

\begin{lemma}[Homogeneous inverses restrict to graphs]
\label{lem:cmod-homogeneous-inv-graphs}
Assume \lk{hypothesis.15.1.15}{Hypothesis\nobreakspace 15.1.15\null }, and suppose that $\widehat B$ is a closed subpolyhedron of $[0,1]\times B'$ with the induced PL structure, for a compact polyhedron $B'$, and that $h(t,b)=t$ on $\widehat B$.
Let $\eta\colon M\to[0,1]$ be a PL map on a compact subpolyhedron $M\subseteq\R^n\times B'$.
Put
\begin{equations*}[rCl]
  \Gamma_\eta & = & \bigl\{(x,(\eta(x,b),b)):(x,b)\in M,\ (\eta(x,b),b)\in\widehat B\bigr\},\\
  M_X & = & \bigl\{(x,b)\in M:(\eta(x,b),b)\in\widehat B,\ (x,(\eta(x,b),b))\in\widehat X_0\bigr\},\\
  M_Y & = & \bigl\{(x,b)\in M:(\eta(x,b),b)\in\widehat B,\ (x,(\eta(x,b),b))\in\widehat Y_0\bigr\}.
\end{equations*}
Then $M_X$ and $M_Y$ are compact subpolyhedra of $M$.
If moreover $\widehat F(\widehat X_0\cap\Gamma_\eta)\subseteq\Gamma_\eta$ and $\widehat{F^{-1}}(\widehat Y_0\cap\Gamma_\eta)\subseteq\Gamma_\eta$, then $\widehat F$ and $\widehat{F^{-1}}$ restrict via the graph embedding to mutually inverse PL isomorphisms $M_X\xrightarrow{\cong}M_Y$ over $B'$.
\end{lemma}
\begin{proof}[prf:cmod-homogeneous-inv-graphs]
Let $N\subseteq M$ be the preimage of $\widehat B$ under the PL map $(x,b)\mapsto(\eta(x,b),b)$.
Since $\widehat B$ is a closed subpolyhedron of $[0,1]\times B'$, the set $N$ is a compact subpolyhedron of $M$, and the graph embedding
\[
  e\colon N\longrightarrow\R^n\times\widehat B,
  \qquad
  e(x,b)=\bigl(x,(\eta(x,b),b)\bigr),
\]
is an injective PL map with image $\Gamma_\eta$ (\lk{lemma.11.1.24}{Lemma\nobreakspace 11.1.24\null }).
For $D\in\{X,Y\}$, the scaled carrier $\widehat D_0$ is a compact subpolyhedron of $\R^n\times\widehat B$ (\lk{section*.1925}{Lemma\nobreakspace 15.1.16\null \nobreakspace\textup{{\textup  {(i)}}\null }}).
Hence $M_D=e^{-1}(\widehat D_0)$ is a compact subpolyhedron of $M$ (\lk{lemma.11.1.24}{Lemma\nobreakspace 11.1.24\null }), and $e$ restricts to a PL isomorphism $e_D\colon M_D\xrightarrow{\cong}\widehat D_0\cap\Gamma_\eta$ (\lk{section*.1248}{Lemma\nobreakspace 11.1.17\null \nobreakspace\textup{{\textup  {(ii)}}\null }}).

By the two preservation hypotheses, the mutually inverse PL isomorphisms of \lk{section*.1926}{Lemma\nobreakspace 15.1.16\null \nobreakspace\textup{{\textup  {(ii)}}\null }} restrict to mutually inverse PL isomorphisms between $\widehat X_0\cap\Gamma_\eta$ and $\widehat Y_0\cap\Gamma_\eta$ over $\widehat B$.
Conjugating them by $e_X$ and $e_Y$ yields the required PL isomorphisms $M_X\xrightarrow{\cong}M_Y$ over $B'$.
\end{proof}

\begin{lemma}[Homogeneous evaluation transports sampled partitions]
\label{lem:cmod-homogeneous-sampling-transport}
Assume \lk{hypothesis.15.1.15}{Hypothesis\nobreakspace 15.1.15\null }.
Then $\widehat F$ fixes $\{0\}\times h^{-1}(0)$ pointwise, and for every $S\subseteq X$, $\widehat F(\widehat S)=\widehat{F(S)}$.
Consequently, for every partition $\mathcal P$ of $X$, with $\mathcal P'=\{F(S):S\in\mathcal P\}$, and every partition $\mathcal Z$ of $\{0\}\times h^{-1}(0)$,
\[
  \bigl\{\widehat F(U):U\in\widehat{\mathcal P}_{\mathcal Z}\bigr\}=\widehat{\mathcal P'}_{\mathcal Z}.
\]
\end{lemma}
\begin{proof}[prf:cmod-homogeneous-sampling-transport]
Over $\{h=0\}$ we have $\widehat f=0$, so $\widehat F$ fixes $\{0\}\times h^{-1}(0)$ pointwise.
For $h(z)>0$, we have $\widehat F(x,z)\in\widehat{F(S)}$ if and only if $F(x/h(z),\omega(z)/h(z),\samp_{h(z)}(q(z)))\in F(S)$, that is, $(x,z)\in\widehat S$.
Since $\widehat F$ is bijective over each $z\in\widehat B$ (\lk{section*.1926}{Lemma\nobreakspace 15.1.16\null \nobreakspace\textup{{\textup  {(ii)}}\null }}), this gives $\widehat F(\widehat S)=\widehat{F(S)}$.
Applying this identity to every $S\in\mathcal P$ yields the partition identity.
\end{proof}

\begin{lemma}[Homogenizing a chart at positive height]
\label{lem:cmod-homogenized-chart}
Let $a,d_1,d_2,p\geq0$, let $P_1\subseteq\R^{d_1}$ be a closed convex polyhedral cone, let $P_2$ be a polyhedron, let $B'\subseteq\R^{d_2}\times\Delta^p$ be a Euclidean polyhedron (\lk{definition.15.1.12}{Definition\nobreakspace 15.1.12\null }), and let $U\subseteq\R^a\times P_1\times P_2$ be an open neighbourhood of $(x_0,\nu_0,w_0)$.
Let
\[
  h\colon\pr_{P_2}(U)\longrightarrow(0,1],
  \qquad
  \tilde b\colon\pr_{P_2}(U)\longrightarrow\R^{d_2},
  \qquad
  q\colon\pr_{P_2}(U)\longrightarrow\Delta^p
\]
be PL maps such that the sampling map
\[
  \Phi\colon U\longrightarrow\R^a\times P_1\times B',
  \qquad
  \Phi(x,\nu,w)=\bigl(x/h(w),\;\nu/h(w),\;\beta(w)\bigr),
\]
where $\beta(w)=(\tilde b(w)/h(w),\,\samp_{h(w)}(q(w)))$ (\lk{notation.11.1.32}{Notation\nobreakspace 11.1.32\null }), takes values in $\R^a\times P_1\times B'$.
Let $\mathcal F$ be a partition of a subset of $\R^a\times P_1\times B'$ containing $\Phi(U)$.
Suppose given:
\begin{itemize}
  \item a positively homogeneous Euclidean polyhedron $F$ carrying a positively homogeneous stratification in $\PLStrat$, together with a degree-$1$ positively homogeneous PL map $\pi_1\colon F\to P_1$;
  \item an open neighbourhood $F_0\subseteq F$ of a point $f_0\in F$ with $\pi_1(f_0)=\nu_0/h(w_0)$, an open neighbourhood $V\subseteq B'$ of $\beta(w_0)$, and an open neighbourhood $O\subseteq\R^a\times P_1\times B'$ of $\Phi(x_0,\nu_0,w_0)$;
  \item a stratified PL isomorphism $\varphi\colon F_0\times V\xrightarrow{\cong}\mathcal F|_O$ (with $V$ carrying one stratum) such that $\varphi(f_0,\beta(w_0))=\Phi(x_0,\nu_0,w_0)$ and
  \[
    \varphi(f,b)=\bigl(\xi(f,b),\,\pi_1(f),\,b\bigr),
    \qquad
    \varphi^{-1}(y,\nu',b)=\bigl(\eta(y,\nu',b),\,b\bigr)
  \]
  for PL maps $\xi\colon F_0\times V\to\R^a$ and $\eta\colon O\to F_0$;
  \item an open neighbourhood $W_F\subseteq F$ of $h(w_0)f_0$ and a connected open neighbourhood $W_2\subseteq\pr_{P_2}(U)$ of $w_0$ such that, for every $(f_{\mathrm{sc}},w)\in W_F\times W_2$, one has $f_{\mathrm{sc}}/h(w)\in F_0$, $\beta(w)\in V$, and
  \[
    \widehat\varphi(f_{\mathrm{sc}},w)
    =\Bigl(h(w)\,\xi\bigl(f_{\mathrm{sc}}/h(w),\,\beta(w)\bigr),\;\pi_1(f_{\mathrm{sc}}),\;w\Bigr)\in U.
  \]
\end{itemize}
Then the set
\[
  O'=\bigl\{(x,\nu,w)\in U:w\in W_2,\ \Phi(x,\nu,w)\in O,\ h(w)\,\eta(\Phi(x,\nu,w))\in W_F\bigr\}
\]
is an open neighbourhood of $(x_0,\nu_0,w_0)$ in $U$, and $\widehat\varphi\colon W_F\times W_2\xrightarrow{\cong}O'$ is a PL homeomorphism with inverse $\widehat\varphi^{-1}(x,\nu,w)=(h(w)\,\eta(\Phi(x,\nu,w)),\,w)$ satisfying the following properties:
\begin{enumerate}[label=\textup{(\roman*)}]
  \item\ilb{item:cmod-homogenized-chart-projections} $\pr_{P_1\times P_2}\circ\widehat\varphi=(\pi_1,\id_{W_2})$ and $\Phi\circ\widehat\varphi(f_{\mathrm{sc}},w)=\varphi(f_{\mathrm{sc}}/h(w),\beta(w))$ for every $(f_{\mathrm{sc}},w)\in W_F\times W_2$;
  \item\ilb{item:cmod-homogenized-chart-strata} for every stratum $\Sigma$ of the open restriction $W_F$, the image $\widehat\varphi(\Sigma\times W_2)$ is a connected component of $\Phi^{-1}(S)\cap O'$ for a unique stratum $S\in\mathcal F$, and every connected component of $\Phi^{-1}(S)\cap O'$ ($S\in\mathcal F$) has this form.
\end{enumerate}
\end{lemma}
\begin{proof}[prf:cmod-homogenized-chart]
\emph{Step~1: $\widehat\varphi\colon W_F\times W_2\to O'$ is a PL homeomorphism.}
Since $h>0$, $\Phi$, and $\eta$ are continuous and $h(w_0)\,\eta(\Phi(x_0,\nu_0,w_0))=h(w_0)f_0\in W_F$, the set $O'$ is an open neighbourhood of $(x_0,\nu_0,w_0)$ in $U$.
Define $\widehat\psi\colon O'\to W_F\times W_2$ by $\widehat\psi(x,\nu,w)=(h(w)\,\eta(\Phi(x,\nu,w)),\,w)$.
For every $(f_{\mathrm{sc}},w)\in W_F\times W_2$, degree-$1$ homogeneity of $\pi_1$ gives $\pi_1(f_{\mathrm{sc}})/h(w)=\pi_1(f_{\mathrm{sc}}/h(w))$ and hence
\[
  \Phi\bigl(\widehat\varphi(f_{\mathrm{sc}},w)\bigr)
  =\Bigl(\xi\bigl(f_{\mathrm{sc}}/h(w),\,\beta(w)\bigr),\;\pi_1\bigl(f_{\mathrm{sc}}/h(w)\bigr),\;\beta(w)\Bigr)
  =\varphi\bigl(f_{\mathrm{sc}}/h(w),\,\beta(w)\bigr)\in O.
\]
Applying $\eta$ yields $h(w)\,\eta(\Phi(\widehat\varphi(f_{\mathrm{sc}},w)))=h(w)\cdot(f_{\mathrm{sc}}/h(w))=f_{\mathrm{sc}}\in W_F$.
Thus $\widehat\varphi(W_F\times W_2)\subseteq O'$ and $\widehat\psi\circ\widehat\varphi=\id_{W_F\times W_2}$.
Conversely, let $(x,\nu,w)\in O'$ and set $f_{\mathrm{sc}}=h(w)\,\eta(\Phi(x,\nu,w))\in W_F$.
Because $\Phi(x,\nu,w)\in O$, applying $\varphi$ to $\varphi^{-1}(\Phi(x,\nu,w))=(f_{\mathrm{sc}}/h(w),\beta(w))$ yields
\[
  \xi\bigl(f_{\mathrm{sc}}/h(w),\,\beta(w)\bigr)=x/h(w),
  \qquad
  \pi_1\bigl(f_{\mathrm{sc}}/h(w)\bigr)=\nu/h(w).
\]
Multiplying by $h(w)>0$ gives $\widehat\varphi(\widehat\psi(x,\nu,w))=(x,\nu,w)$, so $\widehat\psi=\widehat\varphi^{-1}$.
The domains $F_0\times V$ of $\xi$ and $O$ of $\eta$ are Euclidean polyhedra (\lk{lemma.11.1.21}{Lemma\nobreakspace 11.1.21\null }, \lk{lemma.11.1.15}{Lemma\nobreakspace 11.1.15\null }).
Since $h>0$, the homogeneous evaluations $h\,\xi(f_{\mathrm{sc}}/h,\tilde b/h,\samp_h(q))$ and $h\,\eta(x/h,\nu/h,\tilde b/h,\samp_h(q))$ are therefore PL by \lk{corollary.15.1.13}{Corollary\nobreakspace 15.1.13\null }.
Because $\pi_1$ is PL, $\widehat\varphi$ and $\widehat\varphi^{-1}$ are mutually inverse PL homeomorphisms satisfying~\lk{section*.1930}{\textup{{\textup  {(i)}}\null }}.

\emph{Step~2: matching of evaluated strata.}
Both open restrictions $W_F$ and $F_0$ lie in $\PLStrat$ (\lk{lemma.11.2.36}{Lemma\nobreakspace 11.2.36\null }).
Write $\mu\colon W_F\times W_2\to F_0$ for the continuous map $\mu(f_{\mathrm{sc}},w)=f_{\mathrm{sc}}/h(w)$.
Let $\Sigma$ be a stratum of $W_F$, contained in a unique stratum $\widetilde\Sigma$ of $F$.
Because $F$ is positively homogeneous and $h(w)>0$, $\mu$ maps $\Sigma\times W_2$ into $\widetilde\Sigma\cap F_0$.
Since $\Sigma$ and $W_2$ are connected, $\Sigma\times W_2$ is connected, so $\mu(\Sigma\times W_2)$ lies in a unique connected component $C_\Sigma$ of $\widetilde\Sigma\cap F_0$, a single stratum of $F_0\in\PLStrat$.
Since $\varphi\colon F_0\times V\xrightarrow{\cong}\mathcal F|_O$ is a stratified PL isomorphism with $V$ carrying one stratum, $\varphi(C_\Sigma\times V)$ is a single stratum of $\mathcal F|_O$, hence a connected component of $S_\Sigma\cap O$ for a unique stratum $S_\Sigma\in\mathcal F$.
By~\lk{section*.1930}{\textup{{\textup  {(i)}}\null }}, $\widehat\varphi(\Sigma\times W_2)$ is therefore a connected subset of $\Phi^{-1}(S_\Sigma)\cap O'$.

Suppose $\Sigma_1$ and $\Sigma_2$ are distinct strata of $W_F$ with $S_{\Sigma_1}=S_{\Sigma_2}=S$, contained in strata $\widetilde\Sigma_1$ and $\widetilde\Sigma_2$ of $F$ with components $C_{\Sigma_1}\subseteq\widetilde\Sigma_1\cap F_0$ and $C_{\Sigma_2}\subseteq\widetilde\Sigma_2\cap F_0$.
If $C_{\Sigma_1}=C_{\Sigma_2}$, then $\widetilde\Sigma_1=\widetilde\Sigma_2$, so $\Sigma_1$ and $\Sigma_2$ are distinct connected components of $\widetilde\Sigma_1\cap W_F$; since $\widetilde\Sigma_1$ is a PL manifold with boundary (\lk{section*.1296}{Proposition\nobreakspace 11.2.31\null \nobreakspace\textup{{\textup  {(i)}}\null }}), it is locally connected, so $\Sigma_1$ and $\Sigma_2$ are mutually separated in $W_F$, and $\Sigma_1\times W_2$ and $\Sigma_2\times W_2$ are mutually separated in $W_F\times W_2$.
If $C_{\Sigma_1}\neq C_{\Sigma_2}$, then $\varphi(C_{\Sigma_1}\times V)$ and $\varphi(C_{\Sigma_2}\times V)$ are distinct connected components of $S\cap O$, hence closed in $S\cap O$ and mutually separated in $O$.
Because $\varphi$ is a homeomorphism, $C_{\Sigma_1}\times V$ and $C_{\Sigma_2}\times V$ are mutually separated in $F_0\times V$, so $C_{\Sigma_1}$ and $C_{\Sigma_2}$ are mutually separated in $F_0$.
Pulling back along the continuous map $\mu\colon W_F\times W_2\to F_0$ shows that $\Sigma_1\times W_2$ and $\Sigma_2\times W_2$ are again mutually separated in $W_F\times W_2$.

Because the strata of $W_F\in\PLStrat$ are locally finite in $W_F$ (\lk{section*.1297}{Proposition\nobreakspace 11.2.31\null \nobreakspace\textup{{\textup  {(ii)}}\null }}), the pairwise separated connected sets $\Sigma\times W_2$ with $S_\Sigma=S$ form a locally finite partition of $\widehat\varphi^{-1}(\Phi^{-1}(S)\cap O')$; each is therefore disjoint from the closure of the union of the others, hence clopen in $\widehat\varphi^{-1}(\Phi^{-1}(S)\cap O')$ and thus a connected component.
Transporting along the homeomorphism $\widehat\varphi$ shows that the sets $\widehat\varphi(\Sigma\times W_2)$ with $S_\Sigma=S$ are the connected components of $\Phi^{-1}(S)\cap O'$.
\end{proof}

In \lk{lemma.15.1.19}{Lemma\nobreakspace 15.1.19\null }, the cases $a=0$, $d_1=0$, or $d_2=0$ omit the corresponding zero-dimensional Euclidean factors.

\begin{lemma}[Row charts pull back along positive-mass rescalings]
\label{lem:cmod-homogenized-row-chart}
Let $k,k',p\geq0$, $0\leq m\leq k$, $0\leq m'\leq k'$, $0\leq d_0\leq d\leq n$, and $J_0\subseteq\{n-d+1,\ldots,n\}$ with $\abs{J_0}=d-d_0$.
Split $x\in\R^n$ as
\[
  x=\bigl(x_{\mathrm{head}},\,x_{\mathrm{tail}},\,x_{J_0}\bigr),
\]
where $x_{\mathrm{head}}=(x_1,\ldots,x_{n-d})$, $x_{J_0}\in\R^{\abs{J_0}}$, and $x_{\mathrm{tail}}\in\R^{d_0}$ consists of the remaining last $d_0$ coordinates, so $(x_{\mathrm{tail}},x_{J_0})$ is a permutation of $\last_d x$.
Let $K$ be a parameter polytope (\lk{definition.11.2.39}{Definition\nobreakspace 11.2.39\null }), set $P_0=\Row_m^k\times\Delta^p\times K$ and $P'_0=\Row_{m'}^{k'}\times\Delta^p$, let $(x_0,z_0)\in\mathring D^n\times P_0$, and let $U\subseteq\mathring D^n\times P_0$ be an open neighbourhood of $(x_0,z_0)$.
Let $h\colon\pr_{\last_d x,P_0}(U)\to(0,1]$ and $Z\colon\pr_{\last_d x,P_0}(U)\to\R^{k'}$ be PL maps such that the map
\[
  \Phi\colon U\longrightarrow\mathring D^{n-\abs{J_0}}\times P'_0,
  \qquad
  \Phi(x,z)=\bigl(x_{\mathrm{head}}/h,\;x_{\mathrm{tail}}/h,\;Z/h,\;\samp_h(q)\bigr),
\]
where $q=\pr_{\Delta^p}(z)$ and $h=h(\last_d x,z)$ (\lk{notation.11.1.32}{Notation\nobreakspace 11.1.32\null }), is well defined.
(When $k'=0$, the map $Z$ is omitted.)
If a partition $\mathcal F$ of $\mathring D^{n-\abs{J_0}}\times P'_0$ has a row chart $\varphi\colon V\times\Cone(L)\xrightarrow{\cong}\mathcal F|_O$ of spatial dimension $d_0$ with link $L$ at $\Phi(x_0,z_0)$ over $P'_0$ (\lk{definition.13.2.16}{Definition\nobreakspace 13.2.16\null }), then there exist an open neighbourhood $O'\subseteq U$ of $(x_0,z_0)$ and a row chart $V'\times\Cone(L)\xrightarrow{\cong}(\Phi^*\mathcal F)|_{O'}$ of spatial dimension $d$ at $(x_0,z_0)$ over $P_0$.
\end{lemma}
\begin{proof}[prf:cmod-homogenized-row-chart]
We apply \lk{lemma.15.1.19}{Lemma\nobreakspace 15.1.19\null } with cone fibre $F=\Cone(L)$ and then re-expand the shrunk cone.
Fix a finite compatible triangulation $\mathcal T$ of $L$, realizing $\Cone(L)$ as a positively homogeneous cone in Euclidean space with homogeneous radius $\rho_{\mathcal T}$ (\lk{definition.11.2.15}{Definition\nobreakspace 11.2.15\null }); this cone belongs to $\PLStrat$ (\lk{lemma.11.2.38}{Lemma\nobreakspace 11.2.38\null }).
Because $(\last_{d_0},\pr_{P'_0})\circ\varphi=\pr_V$, the chart $\varphi$ has the form $\varphi(b,\nu)=(\xi(\nu,b),b)$ and $\varphi^{-1}(y_{\mathrm{head}},b)=(b,\eta(y_{\mathrm{head}},b))$ with $b=(y_{\mathrm{tail}},Z',q')\in V\subseteq\R^{d_0}\times P'_0$.

Set $a=n-d$, $P_1=\{0\}$, $P_2=\pr_{\last_d x,P_0}(U)$, $B'=\R^{d_0}\times P'_0$, $w_0=(\last_d x_0,z_0)$, $\tilde b(\last_d x,z)=(x_{\mathrm{tail}},Z(\last_d x,z))$, and $F=F_0=\Cone(L)$ with $f_0=0$.
Since $h(w_0)>0$ and $\varphi(\beta(w_0),0)=\Phi(x_0,z_0)$, continuity and compactness of $L$ yield $\varepsilon>0$ and a connected relatively open neighbourhood $V'\subseteq\pr_{\last_d x,P_0}(U)$ of $w_0$, contained in one stratum of $\R^d\times P_0$, such that $W_F=\Cone_{<\varepsilon}(L)$ and $W_2=V'$ satisfy the neighbourhood compatibility condition of \lk{lemma.15.1.19}{Lemma\nobreakspace 15.1.19\null }.
By \lk{lemma.15.1.19}{Lemma\nobreakspace 15.1.19\null }, there exist an open neighbourhood $O'\subseteq U$ of $(x_0,z_0)$ and a PL homeomorphism $\widehat\varphi\colon V'\times\Cone_{<\varepsilon}(L)\xrightarrow{\cong}O'$ (after swapping factors) such that $\pr_{\last_d x,P_0}\circ\widehat\varphi=\pr_{V'}$, $\widehat\varphi$ maps each $V'\times(\Sigma\cap\Cone_{<\varepsilon}(L))$ onto a connected component of $\Phi^{-1}(S)\cap O'$, and $\widehat\varphi$ maps $V'\times\{0\}$ onto the piece through $(x_0,z_0)$.
Precomposing $\widehat\varphi$ with the stratified PL isomorphism $\id_{V'}\times\operatorname{sh}_\varepsilon\colon V'\times\Cone(L)\xrightarrow{\cong}V'\times\Cone_{<\varepsilon}(L)$ (\lk{lemma.11.2.38}{Lemma\nobreakspace 11.2.38\null }) yields the required row chart of $\Phi^*\mathcal F$ at $(x_0,z_0)$.
\end{proof}

\begin{lemma}[Row germs homogenized at positive height are locally fan products]
\label{lem:cmod-homogenized-fan-product}
Let $n'\geq1$, $k,p\geq0$, and $r_*\in(0,1)$, and let $\mathcal F$ be a coordinate-flag row germ on $\mathring D^{n'}\times\DSt{k}\times\Delta^p$ (\lk{definition.13.4.5}{Definition\nobreakspace 13.4.5\null }).
On the open set
\[
  U=\bigl\{(y,h,T,q)\in\R^{n'}\times[r_*,1]\times\DSt{k}\times\Delta^p:\norm{y}_\infty<h\bigr\},
\]
define the evaluation map (\lk{notation.11.1.32}{Notation\nobreakspace 11.1.32\null }, \lk{section*.1262}{Lemma\nobreakspace 11.1.33\null \nobreakspace\textup{{\textup  {(v)}}\null }})
\[
  \mathrm{ev}\colon U\longrightarrow\mathring D^{n'}\times\DSt{k}\times\Delta^p,
  \qquad
  \mathrm{ev}(y,h,T,q)=\bigl(y/h,\;\Trunc_h(T)/h,\;\samp_h(q)\bigr).
\]
Let $(y_0,h_0,T_0,q_0)\in U$ with $T_0\in\Row_m^k$, let $n'-c$ ($0\leq c\leq n'$) be the relative spatial dimension of the stratum of $\mathcal F$ containing $\mathrm{ev}(y_0,h_0,T_0,q_0)$, and split $y=(y_{\leq c},y_{>c})$.
Then there exist the following data:
\begin{itemize}
  \item an open neighbourhood $W_{\mathrm{fan}}$ of $(0,0)$ in a positively homogeneous fan $F_{\mathrm{norm}}\subseteq\R^c\times\DCone^{\mathrm{cum}}_{k-m}$ in $\PLStrat$;
  \item connected relatively open neighbourhoods $V_{>c}\subseteq\R^{n'-c}$ of $(y_0)_{>c}$, $V_{\leq m}$ of $(T_0)_{\leq m}$ in $\{1\geq T_1\geq\cdots\geq T_m>0\}$, $V_q\subseteq\Delta^p$ of $q_0$, and $J_h\subseteq[r_*,1]$ of $h_0$;
  \item an open neighbourhood $\Omega_0\subseteq U$ of $(y_0,h_0,T_0,q_0)$;
  \item with $W_0=W_{\mathrm{fan}}\times V_{>c}\times V_{\leq m}\times V_q\in\PLStrat$, a PL homeomorphism
  \[
    \widehat\Xi\colon W_0\times J_h\xrightarrow{\;\cong\;}\Omega_0,
  \]
\end{itemize}
with the following properties:
\begin{enumerate}[label=\textup{(\roman*)}]
  \item $\widehat\Xi$ commutes with the projections to $(y_{>c},T,q,h)$;
  \item for every stratum $\Sigma\in W_{\mathrm{fan}}$, the image $\widehat\Xi(\Sigma\times V_{>c}\times V_{\leq m}\times V_q\times J_h)$ is a connected component of $\Omega_0\cap\mathrm{ev}^{-1}(S)$ for a unique stratum $S\in\mathcal F$, and every connected component of $\Omega_0\cap\mathrm{ev}^{-1}(S)$ ($S\in\mathcal F$) has this form.
\end{enumerate}
Here $\R^0=\{0\}$ when $c=0$, and $V_{\leq0}=\{0\}$ when $m=0$.
\end{lemma}
\begin{proof}[prf:cmod-homogenized-fan-product]
We reduce $\mathcal F$ across rows near $\mathrm{ev}(y_0,h_0,T_0,q_0)$ and apply \lk{lemma.15.1.19}{Lemma\nobreakspace 15.1.19\null }.

\emph{Step~1: row reduction near $(T_0,h_0)$.}
Because $T_0\in\Row_m^k$ and $h_0\geq r_*>0$, the sampled point $s_0=\Trunc_{h_0}(T_0)/h_0$ lies in $\Row_m^k$, with $T_m(s_0)=\min(T_{0,m},h_0)/h_0>0$ when $m\geq1$.
Choose row-reduction coordinates $(U_{\mathrm{row}},P_{\mathrm{row}},\xi)$ at $s_0$ (\lk{construction.13.4.6}{Construction\nobreakspace 13.4.6\null }) and an open neighbourhood $U_{\mathrm{tail}}\subseteq U$ of $(y_0,h_0,T_0,q_0)$ as follows:
\begin{itemize}
  \item If $m=0$, take \lk{section*.1393}{Construction\nobreakspace 13.4.6\null \nobreakspace\textup{{\textup  {(1)}}\null }}\textup{(b)} ($P_{\mathrm{row}}=\{0\}$, and $U_{\mathrm{row}}=\{T_1<1\}$ when $k\geq1$ or $U_{\mathrm{row}}=\DSt{0}$ when $k=0$), and define $U_{\mathrm{tail}}\subseteq U$ by $T_1<r_*$ when $k\geq1$, and $U_{\mathrm{tail}}=U$ when $k=0$.
  Then $(y_0,h_0,T_0,q_0)\in U_{\mathrm{tail}}$, and on $U_{\mathrm{tail}}$ we have $T_1<r_*\leq h$ (when $k\geq1$), so $\Trunc_h(T)=T$ and $\Trunc_h(T)/h\in U_{\mathrm{row}}$.
  \item If $m\geq1$, choose $0<\delta<\min(T_{0,m},h_0)/h_0$, take \lk{section*.1395}{Construction\nobreakspace 13.4.6\null \nobreakspace\textup{{\textup  {(3)}}\null }} with this $\delta$, and define $U_{\mathrm{tail}}\subseteq U$ by $T_m>\delta h$ together with $T_{m+1}<\delta r_*$ when $m<k$.
  Then $(y_0,h_0,T_0,q_0)\in U_{\mathrm{tail}}$ because $T_{0,m}\geq\min(T_{0,m},h_0)>\delta h_0$ and, when $m<k$, $T_{0,m+1}=0<\delta r_*$.
  On $U_{\mathrm{tail}}$, we have $\Trunc_h(T)_m/h=\min(T_m/h,1)>\delta$ (so $\Trunc_h(T)_{\leq m}/h\in P_{\mathrm{row}}$) and, when $m<k$, $T_{m+1}<\delta r_*\leq\delta h<h$ (so $\Trunc_h(T)_{>m}=T_{>m}$ and $T_{m+1}/h<\delta$), giving $\Trunc_h(T)/h\in U_{\mathrm{row}}$.
\end{itemize}
In these coordinates, $\mathcal F$ is a coordinate-flag row germ over $\DCone^{\mathrm{cum}}_{k-m}\times(P_{\mathrm{row}}\times\Delta^p)$ (\lk{lemma.13.4.7}{Lemma\nobreakspace 13.4.7\null }, \lk{lemma.13.4.8}{Lemma\nobreakspace 13.4.8\null }) whose sampled point $\mathrm{ev}(y_0,h_0,T_0,q_0)$ has directed tail~$0$.

\emph{Step~2: the fan chart of \lk{theorem.13.4.39}{Theorem\nobreakspace 13.4.39\null }.}
By \lk{section*.1458}{Theorem\nobreakspace 13.4.39\null \nobreakspace\textup{{\textup  {(ii)}}\null }}, there exist a positively homogeneous coordinate-flag row germ $F_{\mathrm{norm}}$ on $\R^c\times\DCone^{\mathrm{cum}}_{k-m}$, an open neighbourhood $F_0\subseteq F_{\mathrm{norm}}$ of $(0,0)$, a relatively open convex neighbourhood $V\subseteq\R^{n'-c}\times P_{\mathrm{row}}\times\Delta^p$, an open neighbourhood $O$ of $\mathrm{ev}(y_0,h_0,T_0,q_0)$, and a stratified PL isomorphism $H\colon F_0\times V\xrightarrow{\cong}\mathcal F|_O$ of the form
\[
  H(v,\nu,y'_{>c},\tau,q')=\bigl(\Xi(v,\nu,y'_{>c},\tau,q'),\,\nu,\,y'_{>c},\,\tau,\,q'\bigr),
\]
with inverse fan coordinate $\Xi^{-1}(y'_{\leq c},\nu,y'_{>c},\tau,q')$, such that $H(\{(0,0)\}\times V)$ is the part in $O$ of the stratum through $\mathrm{ev}(y_0,h_0,T_0,q_0)$.
The fan $F_{\mathrm{norm}}$ belongs to $\PLStrat$ (\lk{definition.13.4.5}{Definition\nobreakspace 13.4.5\null }).

\emph{Step~3: application of \lk{lemma.15.1.19}{Lemma\nobreakspace 15.1.19\null }.}
Set $a=c$, $P_1=\DCone^{\mathrm{cum}}_{k-m}$ (coordinate $\nu=T_{>m}$), $P_2=\R^{n'-c}\times\{1\geq T_1\geq\cdots\geq T_m>0\}\times\Delta^p\times[r_*,1]$ (coordinate $w=(y_{>c},T_{\leq m},q,h)$), $B'=\R^{n'-c}\times P_{\mathrm{row}}\times\Delta^p$, $\tilde b(w)=(y_{>c},\Trunc_h(T)_{\leq m})$, $F=F_{\mathrm{norm}}$, $\pi_1=\pr_{P_1}\colon F\to P_1$, $f_0=(0,0)$, and $\varphi=H$.
On $U_{\mathrm{tail}}$, the sampling map $\Phi$ of \lk{lemma.15.1.19}{Lemma\nobreakspace 15.1.19\null } coincides with $\mathrm{ev}$.
Let $w_0$ be the $P_2$-coordinate of $(y_0,h_0,T_0,q_0)$.
Since $H$ preserves the coordinates $(y'_{>c},\tau,q')$ and $H(\{f_0\}\times V)$ contains $\mathrm{ev}(y_0,h_0,T_0,q_0)$, we have $H(f_0,\beta(w_0))=\mathrm{ev}(y_0,h_0,T_0,q_0)$.
By continuity at $(y_0,h_0,T_0,q_0)$, where $f_0=(0,0)$ and $h_0\geq r_*>0$, choose an open neighbourhood $W_{\mathrm{fan}}\subseteq F_0$ of $(0,0)$ and connected relatively open neighbourhoods $V_{>c}\subseteq\R^{n'-c}$ of $(y_0)_{>c}$, $V_{\leq m}$ of $(T_0)_{\leq m}$, $V_q\subseteq\Delta^p$ of $q_0$, and $J_h\subseteq[r_*,1]$ of $h_0$ such that $W_F=W_{\mathrm{fan}}$ and $W_2=V_{>c}\times V_{\leq m}\times V_q\times J_h$ satisfy the neighbourhood compatibility condition of \lk{lemma.15.1.19}{Lemma\nobreakspace 15.1.19\null } for $U_{\mathrm{tail}}$.
By \lk{lemma.15.1.19}{Lemma\nobreakspace 15.1.19\null }, we obtain an open neighbourhood $\Omega_0\subseteq U_{\mathrm{tail}}\subseteq U$ of $(y_0,h_0,T_0,q_0)$ and a PL homeomorphism $\widehat\Xi\colon W_0\times J_h\xrightarrow{\cong}\Omega_0$ satisfying~\textup{(i)} and~\textup{(ii)}.
Finally, $W_0=W_{\mathrm{fan}}\times V_{>c}\times V_{\leq m}\times V_q$ belongs to $\PLStrat$ by \lk{lemma.11.2.36}{Lemma\nobreakspace 11.2.36\null }, \lk{proposition.11.4.3}{Proposition\nobreakspace 11.4.3\null }, and \lk{lemma.11.2.40}{Lemma\nobreakspace 11.2.40\null }.
\end{proof}

\begin{notation}[Active coordinates]
\label{not:cmod-active-coordinates}
For $x\in\R^n$, write $J_{\max}(x)=\{j\in\{1,\ldots,n\}:\abs{x_j}=\norm{x}_\infty\}$.
\end{notation}

\begin{definition}[The normal dimension bound]
\label{def:cmod-normal-dimension-bound}
Let $\varnothing\neq J\subseteq\{1,\ldots,n\}$.
A stratum of relative spatial dimension $d$ \emph{satisfies the normal dimension bound at $J$} if $J\subseteq\{n-d+1,\ldots,n\}$, equivalently $d\geq n-\min J+1$.
\end{definition}

\begin{lemma}[$h$-collars are locally pulled back from one face family]
\label{lem:cmod-collar-local-form}
Let $k,p\geq0$, let $K$ be a parameter polytope (\lk{definition.11.2.39}{Definition\nobreakspace 11.2.39\null }), let $B\in\ProfOp_{n,k,p}$, keep the data of \lk{construction.15.1.7}{Construction\nobreakspace 15.1.7\null }, and let $h$ be a radius function (\lk{definition.15.1.2}{Definition\nobreakspace 15.1.2\null }).
Let $(x_0,T_0,q_0,u_0)$ satisfy $r_0\leq r(x_0)<1$, put $h_0=h(r(x_0),T_0,q_0,u_0)$, and set
\[
  J_0=\bigl\{j\in\{1,\ldots,n\}:\abs{\psi_{r(x_0),h_0}(x_{0,j})}>\beta' h_0\bigr\},
  \qquad
  \epsilon_j=\operatorname{sgn}(x_{0,j})\quad(j\in J_0).
\]
Then $J_0\supseteq J_{\max}(x_0)\neq\varnothing$ (\lk{notation.15.1.22}{Notation\nobreakspace 15.1.22\null }).
On a neighbourhood of $(x_0,T_0,q_0,u_0)$, $r=\max_{j\in J_0}\abs{x_j}$, and the pieces of $\Col_h(B)$ are the rowwise connected components of the preimages of the strata of $B_{J_0}^\epsilon$ under the map
\[
  (x,T,q,u)\longmapsto\bigl(x_{\notin J_0}/h,\;\Trunc_h(T)/h,\;\samp_h(q)\bigr).
\]
In the radial case $h=r$ (with $K=\{\bullet\}$ and $\psi_{r(x_0),r(x_0)}=\id$), the same assertions hold for $\Col_r(B)$ at every $(x_0,T_0,q_0)$ with $0<r(x_0)<1$.
\end{lemma}
\begin{proof}[prf:cmod-collar-local-form]
By \lk{section*.1917}{Lemma\nobreakspace 15.1.4\null \nobreakspace\textup{{\textup  {(i)}}\null }} and our convention $\psi_{r,r}=\id$ for $0<r<r_0$, in both the general and radial cases $\psi_{r,h}$ is odd and increasing, satisfies $\psi_{r,h}(\pm r)=\pm h$, and equals $\id$ on $[-\beta h,\beta h]$ (\lk{construction.15.1.3}{Construction\nobreakspace 15.1.3\null }).
Since $\beta'<1$ and $\psi_{r(x_0),h_0}(\pm r(x_0))=\pm h_0$, we have $J_0\supseteq J_{\max}(x_0)\neq\varnothing$.
For $\ell\notin J_0$, $\abs{\psi_{r(x_0),h_0}(x_{0,\ell})}\leq\beta'h_0<\beta h_0$ gives $\abs{x_{0,\ell}}<\beta h_0$.
By \lk{section*.1918}{Lemma\nobreakspace 15.1.4\null \nobreakspace\textup{{\textup  {(ii)}}\null }} and continuity of $h$, near $(x_0,T_0,q_0,u_0)$ every $j\in J_0$ satisfies $\abs{\psi_{r,h}(x_j)}>\beta' h$, every $\ell\notin J_0$ satisfies $\abs{x_\ell}<\beta h$ (hence $\psi_{r,h}(x_\ell)=x_\ell$), and $r=\max_{j\in J_0}\abs{x_j}$.
Put $w_0=\operatorname{str}_{r(x_0),h_0}(x_0)/h_0$.
By \lk{section*.1919}{Lemma\nobreakspace 15.1.4\null \nobreakspace\textup{{\textup  {(iii)}}\null }}, $w_0\in\partial D^n$.
Applying \lk{section*.1621}{Lemma\nobreakspace 13.12.2\null \nobreakspace\textup{{\textup  {(ii)}}\null }} at $w_0$ with collar width $1-\beta'$ shows that, near $(x_0,T_0,q_0,u_0)$, the pieces of $\Col_h(B)$ are the rowwise connected components of the preimages of the strata of $B_{J_0}^\epsilon$ under $(x,T,q,u)\mapsto(x_{\notin J_0}/h,\Trunc_h(T)/h,\samp_h(q))$.
\end{proof}

\begin{lemma}[The product collar is a product near each face]
\label{lem:cmod-product-collar-faces}
Let $k,p\geq0$, let $K$ be a parameter polytope (\lk{definition.11.2.39}{Definition\nobreakspace 11.2.39\null }), let $B\in\ProfOp_{n,k,p}$, and keep $0<\beta'<\beta<r_0<1$ of \lk{construction.15.1.7}{Construction\nobreakspace 15.1.7\null }.
\begin{enumerate}[label=\textup{(\roman*)}]
  \item\ilb{item:cmod-product-collar-faces-product} For every $(J,\epsilon)\in\mathcal F_n$,
  \[
    (\kappa_J^\epsilon\times\id)^*\Col_1(B)=B_J^\epsilon\times[0,1-r_0)_{\mathrm{st}}^J\times K.
  \]
  \item\ilb{item:cmod-product-collar-faces-normal} If $E\in\Norm_{n,k}(\Delta^p\times K)$ (\lk{definition.13.8.7}{Definition\nobreakspace 13.8.7\null }) has boundary $\partial E=B\times K$ and a collar width greater than $1-r_0$, then $E|_{\{r\geq r_0\}}=\Col_1(B)$.
\end{enumerate}
\end{lemma}
\begin{proof}[prf:cmod-product-collar-faces]
\emph{Assertion~\lk{section*.1936}{\textup{{\textup  {(i)}}\null }}.}
Let $x=\kappa_J^\epsilon(y,w)$ with $y\in D^{n-\abs{J}}$ and $w\in[0,1-r_0)^J$, and put $A=\{i:\abs{x_i}=1\}$ with the signs of $x$.
Both sides refine the partition into the loci on which the signed set $A$ is constant (\lk{section*.1617}{Construction\nobreakspace 13.12.1\null \nobreakspace\textup{{\textup  {(1)}}\null }}, \lk{definition.13.8.7}{Definition\nobreakspace 13.8.7\null }), so we compare them on each locus.

Suppose $A\neq\varnothing$, and put $L=J\cup A$, with signs $\lambda$ inherited from $x$.
Since $\abs{x_i}>\beta'$ for $i\in L$ and $\abs{x_i}<1$ for $i\notin L$, the locus lies in $U_L^\lambda(\partial,1-\beta')$ (\lk{notation.13.8.1}{Notation\nobreakspace 13.8.1\null }).
In the coordinates of $\kappa_L^\lambda$, the coordinates outside $L$ range over $\mathring D^{n-\abs{L}}$, the collar coordinates in $A$ vanish, and those in $L\setminus A\subseteq J$ range over $(0,1-r_0)$.
By \lk{section*.1621}{Lemma\nobreakspace 13.12.2\null \nobreakspace\textup{{\textup  {(ii)}}\null }}, the restriction of $\Col_1(B)$, which equals $\partial_{\mathrm{mk}}(B)\times K$ on $\{r=1\}$, is therefore
\[
  (B_L^\lambda)^\circ\times\{0\}^A\times(0,1-r_0)^{L\setminus A}\times K.
\]
The collar profile of $B_J^\epsilon$ along $L\setminus J$ is $B_L^\lambda$ (\lk{definition.13.8.14}{Definition\nobreakspace 13.8.14\null }), so $B_J^\epsilon\times[0,1-r_0)_{\mathrm{st}}^J\times K$ has the same restriction.

Suppose $A=\varnothing$, so that $y\in\mathring D^{n-\abs{J}}$ and $w\in(0,1-r_0)^J$.
The sampling map of \lk{construction.15.1.5}{Construction\nobreakspace 15.1.5\null } for $h=1$ is
\[
  \Phi_1(x,T,q,u)=(z,T,q),
  \qquad
  z=\operatorname{str}_{r,1}(x).
\]
We show that $(z,T,q)$ and $(\zeta_J^\epsilon(y),T,q)$ lie in the same stratum of $\Ang(B)$.
Put $M=\{i:\abs{x_i}>\beta'\}\supseteq J$, with signs $\mu$ inherited from $x$.
Since $\psi_{r,1}$ is odd, strictly increasing, and equal to $\id$ on $[-\beta,\beta]$ (\lk{construction.15.1.3}{Construction\nobreakspace 15.1.3\null }, \lk{section*.1917}{Lemma\nobreakspace 15.1.4\null \nobreakspace\textup{{\textup  {(i)}}\null }}), both $z$ and $\zeta_J^\epsilon(y)$ lie in $U_M^\mu(\partial,1-\beta')$ and have the same coordinates as $x$ outside $M$.
By \lk{section*.1621}{Lemma\nobreakspace 13.12.2\null \nobreakspace\textup{{\textup  {(ii)}}\null }}, points of $U_M^\mu(\partial,1-\beta')$ with the same coordinates outside $M$ and the same $(T,q)$ lie in the same stratum of $\Ang(B)$.
Hence $\Col_1(B)$ consists on this locus of the rowwise connected components of the preimages of the strata of $\Ang(B)$ under $(y,w,T,q,u)\mapsto(\zeta_J^\epsilon(y),T,q)$.
By \lk{section*.1621}{Lemma\nobreakspace 13.12.2\null \nobreakspace\textup{{\textup  {(ii)}}\null }} and \lk{section*.1382}{Lemma\nobreakspace 13.3.3\null \nobreakspace\textup{{\textup  {(ii)}}\null }}, these are the pieces of $(B_J^\epsilon)^\circ\times(0,1-r_0)^J\times K$.

\emph{Assertion~\lk{section*.1937}{\textup{{\textup  {(ii)}}\null }}.}
Let $a>1-r_0$ be a collar width of $E$, choose $\rho$ with $\max\{\beta,1-a\}<\rho<r_0$, and let $\Col_1^\rho(B)$ be the product collar with inner radius $\rho$ in place of $r_0$.
Its restriction to $\{r\geq r_0\}$ is $\Col_1(B)$ (\lk{section*.1381}{Lemma\nobreakspace 13.3.3\null \nobreakspace\textup{{\textup  {(i)}}\null }}).
By~\lk{section*.1936}{\textup{{\textup  {(i)}}\null }} and \lk{lemma.13.8.8}{Lemma\nobreakspace 13.8.8\null }, $E$ and $\Col_1^\rho(B)$ agree on each of the open sets $\{\pm x_i>\rho\}$ ($1\leq i\leq n$), which cover $\{r>\rho\}$.
The pieces of $E$ are connected and locally connected (\lk{section*.1296}{Proposition\nobreakspace 11.2.31\null \nobreakspace\textup{{\textup  {(i)}}\null }}).
So are those of $\Col_1^\rho(B)$: on $\{r=1\}$ they are the products $S\times K$ with $S\in\partial_{\mathrm{mk}}(B)$, and on $\{\rho<r<1\}$ the homeomorphism $(x,T,q,u)\mapsto(\operatorname{str}_{r,1}(x),r,T,q,u)$ (\lk{lemma.15.1.4}{Lemma\nobreakspace 15.1.4\null }) identifies them with the products $U\times(\rho,1)\times K$ with $U\in\Ang(B)$ (\lk{lemma.13.12.2}{Lemma\nobreakspace 13.12.2\null }).
By \lk{lemma.13.3.5}{Lemma\nobreakspace 13.3.5\null }, $E=\Col_1^\rho(B)$ on $\{r>\rho\}$, and restriction to $\{r\geq r_0\}$ proves the claim.
\end{proof}

\begin{lemma}[The sup-norm radial bundle is trivial over the height]
\label{lem:cmod-radial-trivialization}
Let $k,p\geq0$ and let $B\in\ProfOp_{n,k,p}$ (\lk{definition.13.8.14}{Definition\nobreakspace 13.8.14\null }).
Consider the polyhedron
\[
  \mathcal E=\bigl\{(w,h,T,q)\in\R^n\times(0,1]\times\Delta^k\times\Delta^p:\norm{w}_\infty=h\bigr\},
\]
equipped with the height projection $\mathcal E\to(0,1]$, the observable $(T,q)$, the signed face labels $\{w_i=\pm h\}$ ($1\leq i\leq n$), and the labels given by evaluating the strata of $\partial_{\mathrm{mk}}(B)$ at $(w/h,\Trunc_h(T)/h,\samp_h(q))$ (\lk{notation.11.1.32}{Notation\nobreakspace 11.1.32\null }).
Set $\mathcal E_1=\partial D^n\times\Delta^k\times\Delta^p$, identified with the fibre of $\mathcal E$ at $h=1$.
Then there exists a PL homeomorphism
\[
  G\colon\mathcal E_1\times(0,1]\xrightarrow{\;\cong\;}\mathcal E
\]
over $(0,1]$ that satisfies $G(-,1)=\id_{\mathcal E_1}$ and preserves $(T,q)$, every signed face $\{w_i=\pm h\}$, and every evaluated stratum of $\partial_{\mathrm{mk}}(B)$ and of $\Ang(B)$.
\end{lemma}
\begin{proof}[prf:cmod-radial-trivialization]
For $n=0$, $\mathcal E$ and $\mathcal E_1$ are empty, so let $n\geq1$.
Choose a common collar width $\delta\in(0,1)$ of $B$ (\lk{lemma.13.8.15}{Lemma\nobreakspace 13.8.15\null }).
Let $\lambda$ be the label map on $\mathcal E$ that sends $(w,h,T,q)$ to the pair consisting of the set of signed faces $\{w_i=\pm h\}$ containing it and the stratum of $\partial_{\mathrm{mk}}(B)$ containing $(w/h,\Trunc_h(T)/h,\samp_h(q))$.

\emph{Step~1: local products on $\mathcal E$ over $h$.}
Fix $r_*\in(0,1)$.
We cover $\mathcal E|_{h\geq r_*}$ by open subsets with local products over $h$ preserving $(T,q)$ and the label loci of $\lambda$ (\lk{definition.12.1.1}{Definition\nobreakspace 12.1.1\null }).
For $(J,\epsilon)\in\mathcal F_n$, set $n'=n-\abs{J}$ and
\begin{equations*}[rCl]
  L_J & = & \bigl\{D\in[0,r_*\delta)^J:\min_{j\in J}D_j=0\bigr\},\\
  U_J & = & \bigl\{(y,h,T,q)\in\R^{n'}\times[r_*,1]\times\Delta^k\times\Delta^p:\norm{y}_\infty<h\bigr\}.
\end{equations*}
The set $L_J$ is open in the boundary of the orthant $[0,\infty)^J$, hence a polyhedron (\lk{section*.1327}{Lemma\nobreakspace 11.4.8\null \nobreakspace\textup{{\textup  {(iii)}}\null }}, \lk{lemma.11.2.36}{Lemma\nobreakspace 11.2.36\null }).
The affine map
\[
  L_J\times U_J\longrightarrow\mathcal E,
  \qquad
  (D,y,h,T,q)\longmapsto(w,h,T,q),
\]
with $w_{\notin J}=y$ and $w_j=\epsilon_j(h-D_j)$ for $j\in J$, is a PL homeomorphism onto the open subset of $\mathcal E|_{h\geq r_*}$ where $\abs{w_i}<h$ for $i\notin J$ and $h-\epsilon_jw_j<r_*\delta$ for $j\in J$.
These open subsets cover $\mathcal E|_{h\geq r_*}$, because $(w,h,T,q)$ lies in the one given by $J=\{i:\abs{w_i}=h\}$ and the signs of $w$.

On $L_J\times U_J$, the label $\lambda$ is determined by the set $A=\{j\in J:D_j=0\}$ and the stratum $S$ of $(B_J^\epsilon)^\circ$ containing $(y/h,\Trunc_h(T)/h,\samp_h(q))$.
Indeed, the signed faces containing $(w,h,T,q)$ are the sets $\{w_j=\epsilon_jh\}$ with $j\in A$.
Moreover, $w/h=\kappa_J^\epsilon(y/h,D/h)$ with $D_j/h<\delta$ for every $j\in J$, so by \lk{section*.1621}{Lemma\nobreakspace 13.12.2\null \nobreakspace\textup{{\textup  {(ii)}}\null }} the pair $(A,S)$ determines the piece of $\partial_{\mathrm{mk}}(B)|_{U_J^\epsilon(\partial,\delta)\times\Delta^k\times\Delta^p}$ containing $(w/h,\Trunc_h(T)/h,\samp_h(q))$, and hence its stratum in $\partial_{\mathrm{mk}}(B)$.
It therefore suffices to construct local products of $U_J$ over $h$ preserving $(T,q)$ and $S$, because their products with $\id_{L_J}$ also preserve $A$.

If $\abs{J}=n$, then $S$ is given by the row of $T$, which truncation at $h>0$ preserves, so $U_J=[r_*,1]\times\Delta^k\times\Delta^p$ is already such a product.
If $\abs{J}<n$, then $(B_J^\epsilon)^\circ$ is a coordinate-flag row germ (\lk{section*.1533}{Definition\nobreakspace 13.8.7\null \nobreakspace\textup{{\textup  {(1)}}\null }}, \lk{corollary.13.4.44}{Corollary\nobreakspace 13.4.44\null }, \lk{definition.13.4.5}{Definition\nobreakspace 13.4.5\null }), and \lk{lemma.15.1.21}{Lemma\nobreakspace 15.1.21\null } provides such local products.

\emph{Step~2: dyadic chaining over $(0,1]$.}
For each integer $m\geq0$, set $I_m=[2^{-m-1},2^{-m}]$ and $\mathcal E|_{I_m}=\{(w,h,T,q)\in\mathcal E:h\in I_m\}$.
Each $\mathcal E|_{I_m}$ is a compact polyhedron, and Step~1 with $r_*=2^{-m-1}$ gives local products of $\mathcal E|_{I_m}\to I_m$.
By \lk{proposition.12.1.10}{Proposition\nobreakspace 12.1.10\null } normalized at the right endpoint $h=2^{-m}$, there exists a PL homeomorphism
\[
  G_m\colon\mathcal E|_{h=2^{-m}}\times I_m\xrightarrow{\;\cong\;}\mathcal E|_{I_m}
\]
over $I_m$ with $G_m(-,2^{-m})=\id$, preserving $(T,q)$, every signed face, and every evaluated stratum of $\partial_{\mathrm{mk}}(B)$.
Set $F_0=\id_{\mathcal E_1}$ and define $G$ on $\mathcal E_1\times I_m$ and $F_{m+1}\colon\mathcal E_1\xrightarrow{\cong}\mathcal E|_{h=2^{-m-1}}$ inductively for $m\geq0$ by
\[
  G(z,h)=G_m\bigl(F_m(z),h\bigr)\quad(h\in I_m),
  \qquad
  F_{m+1}(z)=G_m\bigl(F_m(z),2^{-m-1}\bigr).
\]
At $h=2^{-m-1}$, we have $G_{m+1}(F_{m+1}(z),2^{-m-1})=F_{m+1}(z)=G_m(F_m(z),2^{-m-1})$, so adjacent pieces agree on overlaps.
Every point of $\mathcal E_1\times(0,1]$ has a compact subpolyhedral neighbourhood contained in the union of at most two adjacent slabs $\mathcal E_1\times I_m$ (and likewise in $\mathcal E$), so compact gluing (\lk{proposition.A.11.2}{Proposition\nobreakspace A.11.2\null }, \lk{proposition.A.11.13}{Proposition\nobreakspace A.11.13\null }) yields mutually inverse PL homeomorphisms $G\colon\mathcal E_1\times(0,1]\xrightarrow{\cong}\mathcal E$ and $G^{-1}\colon\mathcal E\xrightarrow{\cong}\mathcal E_1\times(0,1]$ over $(0,1]$ with $G(-,1)=\id_{\mathcal E_1}$.
At $h=1$, we have $(w/1,\Trunc_1(T)/1,\samp_1(q))=(w,T,q)$ (\lk{notation.11.1.32}{Notation\nobreakspace 11.1.32\null }), so $G$ preserves $(T,q)$, every signed face, and every evaluated stratum of $\partial_{\mathrm{mk}}(B)$.
By \lk{proposition.13.12.3}{Proposition\nobreakspace 13.12.3\null }, each evaluated stratum of $\Ang(B)$ is a fixed union of evaluated strata of $\partial_{\mathrm{mk}}(B)$, so $G$ also preserves every evaluated stratum of $\Ang(B)$.
\end{proof}

\begin{construction}[Collar trivializations]
\label{con:cmod-collar-trivialization}
Let $k,p\geq0$ and let $B\in\ProfOp_{n,k,p}$ (\lk{definition.13.8.14}{Definition\nobreakspace 13.8.14\null }).
Fix a radial trivialization $G\colon\mathcal E_1\times(0,1]\xrightarrow{\cong}\mathcal E$ of \lk{lemma.15.1.26}{Lemma\nobreakspace 15.1.26\null } for $B$, and write $\upsilon(w,h,T,q)\in\partial D^n$ for the spatial component of $G^{-1}(w,h,T,q)$.
For $0<\beta<r_0<1$, a parameter polytope $K$, and a radius function $h$ on $[r_0,1]\times\Delta^k\times\Delta^p\times K$ (\lk{definition.15.1.2}{Definition\nobreakspace 15.1.2\null }), define the \emph{collar trivialization}
\[
  \Theta_h\colon\{r_0\leq r\leq1\}\times\DSt{k}\times\Delta^p\times K
  \longrightarrow
  \partial D^n\times[r_0,1]\times\DSt{k}\times\Delta^p\times K
\]
by
\[
  \Theta_h(x,T,q,u)=\bigl(\upsilon(\operatorname{str}_{r,s}(x),s,T,q),\,r,\,T,\,q,\,u\bigr),
  \qquad s=h(r,T,q,u)
\]
(\lk{construction.15.1.3}{Construction\nobreakspace 15.1.3\null }, \lk{section*.1919}{Lemma\nobreakspace 15.1.4\null \nobreakspace\textup{{\textup  {(iii)}}\null }}).
In the radial case $h=r$, define the \emph{radial trivialization}
\[
  \Theta_r\colon\{0<r\leq1\}\times\DSt{k}\times\Delta^p
  \longrightarrow
  \partial D^n\times(0,1]\times\DSt{k}\times\Delta^p
\]
by
\[
  \Theta_r(x,T,q)=\bigl(\upsilon(x,r,T,q),\,r,\,T,\,q\bigr).
\]
For $L\subseteq\partial D^n\times\DSt{k}\times\Delta^p$ and an interval $I\subseteq(0,1]$, we write $L\times I$ for the subset of points $(w,s,T,q)$ of the target of $\Theta_r$ with $(w,T,q)\in L$ and $s\in I$, and $L\times I\times K$ for the corresponding subset of the target of $\Theta_h$.
\end{construction}

\begin{lemma}[Collar trivializations straighten $h$-collars]
\label{lem:cmod-collar-trivialization-properties}
Let $k,p\geq0$, let $K$ be a parameter polytope (\lk{definition.11.2.39}{Definition\nobreakspace 11.2.39\null }), let $B\in\ProfOp_{n,k,p}$, keep $0<\beta'<\beta<r_0<1$ of \lk{construction.15.1.7}{Construction\nobreakspace 15.1.7\null }, and let $\Theta_h$ and $\Theta_r$ be as in \lk{construction.15.1.27}{Construction\nobreakspace 15.1.27\null }.
For every radius function $h$ (\lk{definition.15.1.2}{Definition\nobreakspace 15.1.2\null }), $\Theta_h$ is a PL homeomorphism with the following properties:
\begin{enumerate}[label=\textup{(\roman*)}]
  \item\ilb{item:cmod-collar-trivializations-preservation-radial-parameters-signed-faces} $\Theta_h$ commutes with the projections to $(r,T,q,u)$, and for every $1\leq i\leq n$ it maps $\{x_i=\pm r\}$ onto $\{z_i=\pm1\}$;
  \item\ilb{item:cmod-collar-trivializations-trivialization-unit-radius-locus} $\Theta_h(x,T,q,u)=(\operatorname{str}_{r,1}(x),r,T,q,u)$ wherever $h=1$; in particular, $\Theta_h(x,T,q,u)=(x,1,T,q,u)$ at $r=1$;
  \item\ilb{item:cmod-collar-trivializations-trivialization-angular-physical-boundaries} $\Theta_h$ maps $\Col_h(B)|_{\{r_0\leq r<1\}}$ onto $\Ang(B)\times[r_0,1)\times K$ and $\Col_h(B)|_{\{r=1\}}$ onto $\partial_{\mathrm{mk}}(B)\times\{1\}\times K$;
  \item\ilb{item:cmod-collar-trivializations-pointwise-dependence-radius-function} $\Theta_h(x,T,q,u)$ depends on $h$ only through the value $h(r,T,q,u)$;
  \item\ilb{item:cmod-collar-trivializations-transition-automorphisms-between} for every radius function $h'$, the composite $\Theta_{h'}^{-1}\circ\Theta_h$ is a PL automorphism of $\{r_0\leq r\leq1\}\times\DSt{k}\times\Delta^p\times K$ over $(r,T,q,u)$ that maps each $\{x_i=\pm r\}$ onto itself, maps $\Col_h(B)$ onto $\Col_{h'}(B)$, and equals $\id$ on $\{h=h'\}$, in particular on $\{r=1\}$;
  \item\ilb{item:cmod-collar-trivializations-radial-case} in the radial case $h=r$, $\Theta_r$ is a PL homeomorphism on $\{0<r\leq1\}\times\DSt{k}\times\Delta^p$ satisfying~\lk{section*.1940}{\textup{{\textup  {(i)}}\null }}--\lk{section*.1942}{\textup{{\textup  {(iii)}}\null }} with $[r_0,1]$ replaced by $(0,1]$ (omitting $K$), and on $\{r_0\leq r\leq1\}\times\DSt{k}\times\Delta^p\times K$ the map $\Theta_r\times\id_K$ agrees with $\Theta_h$ wherever $h(r,T,q,u)=r$.
\end{enumerate}
\end{lemma}
\begin{proof}[prf:cmod-collar-trivialization-properties]
\emph{Step~1: $\Theta_h$ and $\Theta_r$ are PL homeomorphisms.}
Write $G_{\mathrm{sp}}(z,s,T,q)$ for the spatial component of the radial trivialization $G$ of \lk{lemma.15.1.26}{Lemma\nobreakspace 15.1.26\null }.
For a radius function $h$ and $(x,T,q,u)$ with $r_0\leq r\leq1$ and $s=h(r,T,q,u)$, we have $\norm{\operatorname{str}_{r,s}(x)}_\infty=s\geq r_0>0$ (\lk{section*.1919}{Lemma\nobreakspace 15.1.4\null \nobreakspace\textup{{\textup  {(iii)}}\null }}), so $(\operatorname{str}_{r,s}(x),s,T,q)\in\mathcal E$.
Since $G$ and $\operatorname{str}_{r,s}$ are PL (\lk{lemma.15.1.26}{Lemma\nobreakspace 15.1.26\null }, \lk{section*.1918}{Lemma\nobreakspace 15.1.4\null \nobreakspace\textup{{\textup  {(ii)}}\null }}), $\Theta_h$ is PL with PL inverse
\[
  \Theta_h^{-1}(z,r,T,q,u)=\bigl(\operatorname{str}_{r,s}^{-1}(G_{\mathrm{sp}}(z,s,T,q)),\,T,\,q,\,u\bigr),
  \qquad s=h(r,T,q,u).
\]
In the radial case $h=r$, $\Theta_r(x,T,q)=(\upsilon(x,r,T,q),r,T,q)$ has PL inverse $(z,r,T,q)\mapsto(G_{\mathrm{sp}}(z,r,T,q),T,q)$ on $\partial D^n\times(0,1]\times\DSt{k}\times\Delta^p$.

\emph{Step~2: verification of~\lk{section*.1940}{\textup{{\textup  {(i)}}\null }}--\lk{section*.1945}{\textup{{\textup  {(vi)}}\null }}.}
For~\lk{section*.1940}{\textup{{\textup  {(i)}}\null }}, $\Theta_h$ preserves $(r,T,q,u)$ by definition, $\operatorname{str}_{r,s}$ maps $\{x_i=\pm r\}$ onto $\{w_i=\pm s\}$ (\lk{section*.1917}{Lemma\nobreakspace 15.1.4\null \nobreakspace\textup{{\textup  {(i)}}\null }}), and $\upsilon$ maps $\{w_i=\pm s\}$ onto $\{z_i=\pm1\}$ (\lk{lemma.15.1.26}{Lemma\nobreakspace 15.1.26\null }).
For~\lk{section*.1941}{\textup{{\textup  {(ii)}}\null }}, $G(-,1)=\id_{\mathcal E_1}$ gives $\upsilon(w,1,T,q)=w$, so $\Theta_h(x,T,q,u)=(\operatorname{str}_{r,1}(x),r,T,q,u)$ wherever $s=1$, and at $r=1$ we have $s=1$ and $\operatorname{str}_{1,1}=\id$.
For~\lk{section*.1942}{\textup{{\textup  {(iii)}}\null }}, $(\operatorname{str}_{r,s}(x)/s,\Trunc_s(T)/s,\samp_s(q))=\Phi_h(x,T,q,u)$ (\lk{construction.15.1.5}{Construction\nobreakspace 15.1.5\null }), and $G^{-1}$ preserves the evaluated strata of $\partial_{\mathrm{mk}}(B)$ and $\Ang(B)$ (\lk{lemma.15.1.26}{Lemma\nobreakspace 15.1.26\null }), so $\Theta_h$ carries $\Col_h(B)|_{\{r_0\leq r<1\}}$ onto $\Ang(B)\times[r_0,1)\times K$ and $\Col_h(B)|_{\{r=1\}}$ onto $\partial_{\mathrm{mk}}(B)\times\{1\}\times K$.
For~\lk{section*.1943}{\textup{{\textup  {(iv)}}\null }}, the formula for $\Theta_h(x,T,q,u)$ uses $h$ only through $s=h(r,T,q,u)$.
For~\lk{section*.1944}{\textup{{\textup  {(v)}}\null }}, $\Theta_{h'}^{-1}\circ\Theta_h$ is a PL automorphism over $(r,T,q,u)$ preserving $\{x_i=\pm r\}$ by~\lk{section*.1940}{\textup{{\textup  {(i)}}\null }}, carries $\Col_h(B)$ onto $\Col_{h'}(B)$ by~\lk{section*.1942}{\textup{{\textup  {(iii)}}\null }}, and equals $\id$ on $\{h=h'\}$ (in particular on $\{r=1\}$, where $h=h'=1$) by~\lk{section*.1943}{\textup{{\textup  {(iv)}}\null }}.
For~\lk{section*.1945}{\textup{{\textup  {(vi)}}\null }}, the same verification applies to $\Theta_r$ with $s=r$ and $\operatorname{str}_{r,r}=\id$, and whenever $h(r,T,q,u)=r$ on $\{r_0\leq r\leq1\}$, we have $\operatorname{str}_{r,r}=\id$ and hence $\Theta_h(x,T,q,u)=(\Theta_r(x,T,q),u)$ because both use the same $\upsilon$.
\end{proof}

\begin{notation}[Collar changes]
\label{not:cmod-collar-trivializations}
Let $k,p\geq0$, let $K$ be a parameter polytope (\lk{definition.11.2.39}{Definition\nobreakspace 11.2.39\null }), let $B\in\ProfOp_{n,k,p}$, and keep $0<\beta'<\beta<r_0<1$ and the trivializations of \lk{construction.15.1.27}{Construction\nobreakspace 15.1.27\null }.
For $h,h'$ each either a radius function on $[r_0,1]\times\Delta^k\times\Delta^p\times K$ (\lk{definition.15.1.2}{Definition\nobreakspace 15.1.2\null }) or the radial case $r$ (writing $\Theta_r$ for $\Theta_r\times\id_K$ on $\{r_0\leq r\leq1\}\times\DSt{k}\times\Delta^p\times K$), the \emph{collar change} from $h$ to $h'$ is
\[
  \Theta_{h',h}=\Theta_{h'}^{-1}\circ\Theta_h
  \quad\text{on }\{r_0\leq r\leq1\}\times\DSt{k}\times\Delta^p\times K.
\]
The \emph{extended collar change} $\overline\Theta_{h',h}$ on $D^n\times\DSt{k}\times\Delta^p\times K$ is the map equal to $\Theta_{h',h}$ on $\{r\geq r_0\}$ and to $\id$ on $\{r<r_0\}$.
\end{notation}

By \lk{lemma.15.1.28}{Lemma\nobreakspace 15.1.28\null }\lk{section*.1944}{\textup{{\textup  {(v)}}\null }}--\lk{section*.1945}{\textup{{\textup  {(vi)}}\null }} and compact PL gluing (\lk{proposition.A.11.2}{Proposition\nobreakspace A.11.2\null }), $\overline\Theta_{h',h}$ is a face-preserving PL automorphism of $D^n\times\DSt{k}\times\Delta^p\times K$ over $\DSt{k}\times\Delta^p\times K$ whenever $h=h'$ on $\{r=r_0\}$.

\begin{lemma}[Regularity of $h$-collars]
\label{lem:cmod-collar-regularity}
Let $k,p\geq0$, let $K$ be a parameter polytope (\lk{definition.11.2.39}{Definition\nobreakspace 11.2.39\null }), let $B\in\ProfOp_{n,k,p}$, keep the data of \lk{construction.15.1.7}{Construction\nobreakspace 15.1.7\null }, and let $h$ be a radius function (\lk{definition.15.1.2}{Definition\nobreakspace 15.1.2\null }).
\begin{enumerate}[label=\textup{(\roman*)}]
  \item\ilb{item:cmod-collar-regularity-conicality} The restriction $\Col_h(B)|_{\{r_0<r\leq1\}}$ belongs to $\PLStrat$.
  \item\ilb{item:cmod-collar-regularity-dimension-bound} For every $(x_0,T_0,q_0,u_0)$ with $r_0<r(x_0)<1$ and $T_0\in\Row_m^k$, the stratum of $\Col_h(B)$ containing $(x_0,T_0,q_0,u_0)$ satisfies the normal dimension bound at $J_{\max}(x_0)$ (\lk{notation.15.1.22}{Notation\nobreakspace 15.1.22\null }, \lk{definition.15.1.23}{Definition\nobreakspace 15.1.23\null }).
  \item\ilb{item:cmod-collar-regularity-row-charts} At every such point $(x_0,T_0,q_0,u_0)$, letting $d$ be the relative spatial dimension of that stratum, the restriction of $\Col_h(B)$ to $\{r_0<r<1\}\times\Row_m^k\times\Delta^p\times K$ admits a row chart of spatial dimension $d$ over $\Row_m^k\times\Delta^p\times K$ (\lk{definition.13.2.16}{Definition\nobreakspace 13.2.16\null }).
\end{enumerate}
In the radial case $h=r$ (with $K=\{\bullet\}$), assertions~\lk{section*.1947}{\textup{{\textup  {(i)}}\null }}--\lk{section*.1949}{\textup{{\textup  {(iii)}}\null }} hold for $\Col_r(B)$ with $r_0$ replaced by every $r_*\in(0,1)$; in particular, $\Col_r(B)$ admits basic charts (\lk{definition.11.2.25}{Definition\nobreakspace 11.2.25\null }) at every point of $\{0<r\leq1\}$.
\end{lemma}
\begin{proof}[prf:cmod-collar-regularity]
\emph{Assertion~\lk{section*.1947}{\textup{{\textup  {(i)}}\null }}.}
On the compact polyhedron $\partial D^n\times\DSt{k}\times\Delta^p$, both $\partial_{\mathrm{mk}}(B)$ and $\Ang(B)$ belong to $\PLStrat$ (\lk{lemma.13.12.2}{Lemma\nobreakspace 13.12.2\null }).
Every stratum of $\partial_{\mathrm{mk}}(B)$ is connected (\lk{section*.1296}{Proposition\nobreakspace 11.2.31\null \nobreakspace\textup{{\textup  {(i)}}\null }}), and every stratum of $\Ang(B)$ is a union of strata of $\partial_{\mathrm{mk}}(B)$ (\lk{proposition.13.12.3}{Proposition\nobreakspace 13.12.3\null }), so $\partial_{\mathrm{mk}}(B)\to\Ang(B)$ is a coarsening in $\PLStrat$.
For every $r_*\in(0,1)$, \lk{definition.11.4.10}{Definition\nobreakspace 11.4.10\null }, \lk{theorem.11.4.11}{Theorem\nobreakspace 11.4.11\null }, and \lk{lemma.11.2.40}{Lemma\nobreakspace 11.2.40\null } show that the coarsening cylinder product
\[
  \Cyl_{[0,1-r_*]}\bigl(\partial_{\mathrm{mk}}(B)\longrightarrow\Ang(B)\bigr)\times K
\]
belongs to $\PLStrat$.
For a radius function $h$ (taking $r_*=r_0$), composing $\Theta_h$ (\lk{lemma.15.1.28}{Lemma\nobreakspace 15.1.28\null }) with $(z,r,T,q,u)\mapsto((z,T,q),1-r,u)$ is a PL homeomorphism carrying $\Col_h(B)|_{\{r_0\leq r\leq1\}}$ bijectively onto $\Cyl_{[0,1-r_0]}(\partial_{\mathrm{mk}}(B)\to\Ang(B))\times K$.
Hence $\Col_h(B)|_{\{r_0\leq r\leq1\}}\in\PLStrat$ (\lk{section*.1383}{Lemma\nobreakspace 13.3.3\null \nobreakspace\textup{{\textup  {(iii)}}\null }}), and open restriction gives $\Col_h(B)|_{\{r_0<r\leq1\}}\in\PLStrat$ (\lk{lemma.11.2.36}{Lemma\nobreakspace 11.2.36\null }, \lk{definition.11.1.16}{Definition\nobreakspace 11.1.16\null }).

\emph{Radial case.}
Let $h=r$ (with $K=\{\bullet\}$) and let $U\in\Ang(B)$.
By \lk{section*.1945}{Lemma\nobreakspace 15.1.28\null \nobreakspace\textup{{\textup  {(vi)}}\null }}, $\Theta_r$ maps $\Phi_r^{-1}(U)\cap\{0<r<1\}$ homeomorphically onto the connected set $U\times(0,1)$.
Hence $\Phi_r^{-1}(U)\cap\{0<r<1\}$ is a single piece of $\Col_r(B)$, and for every $r_*\in(0,1)$ it meets $\{r_*\leq r<1\}$ in $\Theta_r^{-1}(U\times[r_*,1))$.
Restricting $\Theta_r$ to $\{r_*\leq r\leq1\}$ and composing with $(z,r,T,q)\mapsto((z,T,q),1-r)$ therefore carries $\Col_r(B)|_{\{r_*\leq r\leq1\}}$ onto $\Cyl_{[0,1-r_*]}(\partial_{\mathrm{mk}}(B)\to\Ang(B))\in\PLStrat$, giving $\Col_r(B)|_{\{r_*<r\leq1\}}\in\PLStrat$ for every $r_*\in(0,1)$.

\emph{Assertions~\lk{section*.1948}{\textup{{\textup  {(ii)}}\null }}--\lk{section*.1949}{\textup{{\textup  {(iii)}}\null }}.}
Treat a radius function $h$ with $r_*=r_0$ and the radial case $h=r$ with arbitrary $r_*\in(0,1)$ together.
Let $(x_0,T_0,q_0,u_0)$ satisfy $r_*<r(x_0)<1$ and $T_0\in\Row_m^k$, and let $J_0$, $\epsilon$, and $h_0$ be as in \lk{lemma.15.1.24}{Lemma\nobreakspace 15.1.24\null }.
Let $S_0$ be the stratum of $B_{J_0}^\epsilon$ containing $(x_{0,\notin J_0}/h_0,\Trunc_{h_0}(T_0)/h_0,\samp_{h_0}(q_0))$, of relative spatial dimension $d_0\geq n-\min J_0+1-\abs{J_0}$ (\lk{definition.13.8.14}{Definition\nobreakspace 13.8.14\null }, \lk{definition.13.8.7}{Definition\nobreakspace 13.8.7\null }, \lk{notation.13.6.5}{Notation\nobreakspace 13.6.5\null }).
The stratum $U$ of $\Ang(B)$ that contains $\Phi_h(x_0,T_0,q_0,u_0)$ has dimension $\dim S_0+\abs{J_0}-1$ (\lk{section*.1621}{Lemma\nobreakspace 13.12.2\null \nobreakspace\textup{{\textup  {(ii)}}\null }}), and $\Theta_h$ identifies the stratum of $\Col_h(B)$ through $(x_0,T_0,q_0,u_0)$ over $\{r_*<r<1\}$ with $U\times(r_*,1)\times K$ (\lk{section*.1942}{Lemma\nobreakspace 15.1.28\null \nobreakspace\textup{{\textup  {(iii)}}\null }}).
Since $\dim S_0=d_0+m+p$, the stratum of $\Col_h(B)$ has relative spatial dimension
\[
  d=\bigl(\dim S_0+\abs{J_0}-1\bigr)+1+\dim K-(m+p+\dim K)=d_0+\abs{J_0}.
\]
By \lk{section*.1510}{Lemma\nobreakspace 13.6.6\null \nobreakspace\textup{{\textup  {(iii)}}\null }}, $J_0\subseteq\{n-d+1,\ldots,n\}$, and $\last_d x$ consists of $x_{J_0}$ and the last $d_0$ coordinates outside $J_0$.
Since $J_{\max}(x_0)\subseteq J_0$, this proves~\lk{section*.1948}{\textup{{\textup  {(ii)}}\null }}.

Since $J_0\subseteq\{n-d+1,\ldots,n\}$, both $r=\max_{j\in J_0}\abs{x_j}$ and $h\geq r_*>0$ depend only on $(\last_d x,T,q,u)$.
The restriction of $(B_{J_0}^\epsilon)^\circ$ to row~$m$ has a row chart of spatial dimension $d_0$ at the sampled point (\lk{corollary.13.4.44}{Corollary\nobreakspace 13.4.44\null }, \lk{lemma.13.2.17}{Lemma\nobreakspace 13.2.17\null }), which is the identity when $\abs{J_0}=n$.
Applying \lk{lemma.15.1.20}{Lemma\nobreakspace 15.1.20\null } to it with $Z=\Trunc_h(T)$ yields the row chart of~\lk{section*.1949}{\textup{{\textup  {(iii)}}\null }}.
\end{proof}

\begin{lemma}[Collars are independent of choices and natural]
\label{lem:cmod-collar-naturality}
Let $k,p\geq0$, let $K$ be a parameter polytope (\lk{definition.11.2.39}{Definition\nobreakspace 11.2.39\null }), let $B\in\ProfOp_{n,k,p}$, keep the data of \lk{construction.15.1.7}{Construction\nobreakspace 15.1.7\null }, and let $h$ be a radius function (\lk{definition.15.1.2}{Definition\nobreakspace 15.1.2\null }).
\begin{enumerate}[label=\textup{(\roman*)}]
  \item\ilb{item:cmod-collar-naturality-parameters} The partition $\Col_h(B)$ does not depend on the choice of $(\beta',\beta)$ with $0<\beta'<\beta<r_0$ and $1-\beta'$ a common collar width of $B$.
  \item\ilb{item:cmod-collar-naturality-restriction} For every $r'_0\in[r_0,1)$, the restriction of $\Col_h(B)$ to $\{r'_0\leq r\leq1\}$ is $\Col_{h|_{\{r\geq r'_0\}}}(B)$.
  \item\ilb{item:cmod-collar-naturality-base-change} For every pair of ordinal maps $\alpha\colon[\ell]\to[k]$ and $\sigma\colon[p']\to[p]$, setting $\chi=\abs{\alpha}\times\abs{\sigma}\times\id_K$ and $\chi^*B=(\abs{\alpha}\times\abs{\sigma})^*B\in\ProfOp_{n,\ell,p'}$, one has
  \[
    \chi^*\Col_h(B)=\Col_{h\circ(\id_{[r_0,1]}\times\chi)}(\chi^*B)
    \qquad\text{and}\qquad
    (\abs{\alpha}\times\abs{\sigma})^*\Col_r(B)=\Col_r(\chi^*B).
  \]
\end{enumerate}
\end{lemma}
\begin{proof}[prf:cmod-collar-naturality]
\emph{Assertion~\lk{section*.1951}{\textup{{\textup  {(i)}}\null }}.}
Suppose $0<\beta'_0<\beta_0\leq\beta_1<r_0<1$ with $1-\beta'_0$ a common collar width of $B$; for $i\in\{0,1\}$, write $\psi_{r,h}^{(\beta_i)}$, $\operatorname{str}_{r,h}^{(\beta_i)}$, and $\Col_h^{(\beta_i)}(B)$ for the objects of \lk{construction.15.1.3}{Construction\nobreakspace 15.1.3\null } and \lk{construction.15.1.7}{Construction\nobreakspace 15.1.7\null } built with $\beta=\beta_i$.
Let $r_0\leq r\leq h\leq1$ and $\norm{x}_\infty=r$.
Then $J_*=\{j:\abs{x_j}>\beta_0 h\}$ is nonempty because $\beta_0 h<r_0\leq r$; put $\epsilon_j=\operatorname{sgn}(x_j)$ for $j\in J_*$.
For every $\ell\notin J_*$, $\abs{x_\ell}\leq\beta_0 h\leq\beta_1 h$ gives $\psi_{r,h}^{(\beta_0)}(x_\ell)=x_\ell=\psi_{r,h}^{(\beta_1)}(x_\ell)$ with $\abs{x_\ell/h}\leq\beta_0<1$.
For every $j\in J_*$ and each $i\in\{0,1\}$, $r-\beta_i h\leq(1-\beta_i)h$ and \lk{section*.1501}{Lemma\nobreakspace 13.5.18\null \nobreakspace\textup{{\textup  {(iv)}}\null }} give $\epsilon_j\psi_{r,h}^{(\beta_i)}(x_j)\geq\abs{x_j}>\beta_0 h>\beta'_0 h$.
Both $\operatorname{str}_{r,h}^{(\beta_0)}(x)/h$ and $\operatorname{str}_{r,h}^{(\beta_1)}(x)/h$ therefore lie in $U_{J_*}^\epsilon(\partial,1-\beta'_0)$ (\lk{notation.13.8.1}{Notation\nobreakspace 13.8.1\null }) with the same projection $x_{\notin J_*}/h\in\mathring D^{n-\abs{J_*}}$, so \lk{section*.1621}{Lemma\nobreakspace 13.12.2\null \nobreakspace\textup{{\textup  {(ii)}}\null }} yields $\Col_h^{(\beta_0)}(B)=\Col_h^{(\beta_1)}(B)$.

\emph{Assertion~\lk{section*.1952}{\textup{{\textup  {(ii)}}\null }}.}
Let $r_0\leq r'_0<1$.
By \lk{lemma.15.1.28}{Lemma\nobreakspace 15.1.28\null }, $\Theta_h$ carries $\Col_h(B)|_{\{r_0\leq r<1\}}$ onto $\Ang(B)\times[r_0,1)\times K$ over $r$.
The pieces of $\Ang(B)\times[r'_0,1)\times K$ are the intersections of those of $\Ang(B)\times[r_0,1)\times K$ with $\{r\geq r'_0\}$, and each is connected.
Hence the restriction of $\Col_h(B)$ to $\{r'_0\leq r\leq1\}$ is $\Col_{h|_{\{r\geq r'_0\}}}(B)$.

\emph{Assertion~\lk{section*.1953}{\textup{{\textup  {(iii)}}\null }}.}
Set $h'=h\circ(\id_{[r_0,1]}\times\chi)$.
Every collar width of $B$ is a collar width of $\chi^*B$ (\lk{section*.1553}{Theorem\nobreakspace 13.9.1\null \nobreakspace\textup{{\textup  {(iv)}}\null }}, \lk{section*.1537}{Lemma\nobreakspace 13.8.10\null \nobreakspace\textup{{\textup  {(i)}}\null }}).
Fix $s\in(0,1]$ and $T'\in\Delta^\ell$, and set $T'_0=1$.
For every $1\leq j\leq k$, the cumulative coordinate $(\abs{\alpha}T')_j=\sum_{\alpha(a)\geq j}t'_a$ is given by
\[
  (\abs{\alpha}T')_j=
  \left\{\begin{equations*}[l'l][t]
    0, & \text{if }\alpha(a)<j\text{ for every }a\in[\ell],\\
    T'_{m_j}, & \text{otherwise, where }m_j=\min\{a\in[\ell]:\alpha(a)\geq j\}.
  \end{equations*}\right.
\]
Combined with \lk{section*.1259}{Lemma\nobreakspace 11.1.33\null \nobreakspace\textup{{\textup  {(ii)}}\null }}, this gives, for every $q'\in\Delta^{p'}$, the identities
\[
  \Trunc_s(\abs{\alpha}T')/s=\abs{\alpha}\bigl(\Trunc_s(T')/s\bigr),
  \qquad
  \samp_s(\abs{\sigma}q')=\abs{\sigma}\bigl(\samp_s(q')\bigr).
\]
Write $\Phi'_{h'}$ for the sampling map of $h'$ over $\DSt{\ell}\times\Delta^{p'}\times K$.
Taking $s=h'(r,T',q',u)$ yields the commutation identity
\[
  (\id_{\partial D^n}\times\abs{\alpha}\times\abs{\sigma})\circ\Phi'_{h'}
  =\Phi_h\circ(\id\times\chi).
\]
Hence \lk{section*.1625}{Lemma\nobreakspace 13.12.4\null \nobreakspace\textup{{\textup  {(ii)}}\null }} and \lk{lemma.13.3.3}{Lemma\nobreakspace 13.3.3\null }\lk{section*.1381}{\textup{{\textup  {(i)}}\null }}--\lk{section*.1382}{\textup{{\textup  {(ii)}}\null }} give $\chi^*\Col_h(B)=\Col_{h'}(\chi^*B)$, and likewise $(\abs{\alpha}\times\abs{\sigma})^*\Col_r(B)=\Col_r(\chi^*B)$ on $\{0<r\leq1\}$.
\end{proof}

\begin{construction}[Product-collar models]
\label{con:cmod-product-collar-model}
Let $k,p\geq0$, let $K$ be a parameter polytope (\lk{definition.11.2.39}{Definition\nobreakspace 11.2.39\null }), let $E\in\Rad_{n,k}(\Delta^p\times K)$ have boundary $B=\partial E$ and a radial collar radius $r_E\in(0,1)$ (\lk{definition.15.1.8}{Definition\nobreakspace 15.1.8\null }), and choose $0<\beta'<\beta<r_0<r_1<1$ with $r_0\geq r_E$ and $1-\beta'$ a common collar width of $B$ (\lk{lemma.13.8.15}{Lemma\nobreakspace 13.8.15\null }, \lk{convention.15.1.6}{Convention\nobreakspace 15.1.6\null }).
Set $h_1(r)=\min\{1,r+2(r-r_1)_+\}$ on $[r_0,1]$; here $h_1$ is a radius function (\lk{definition.15.1.2}{Definition\nobreakspace 15.1.2\null }).
Let $\Theta^E=\overline\Theta_{h_1,r}$ be the extended collar change of \lk{notation.15.1.29}{Notation\nobreakspace 15.1.29\null }:
\[
  \Theta^E\colon D^n\times\DSt{k}\times\Delta^p\times K\longrightarrow D^n\times\DSt{k}\times\Delta^p\times K,
  \qquad
  \Theta^E(x,T,q,u)=
  \left\{\begin{equations*}[l'l][t]
    \Theta_{h_1,r}(x,T,q,u), & r\geq r_0,\\
    (x,T,q,u), & r<r_0.
  \end{equations*}\right.
\]
The resulting partition $E^{\mathrm{pc}}=\Theta^E(E)$ is a \emph{product-collar model} of $E$.
\end{construction}

\begin{lemma}[Normal radial families are isomorphic to normal families]
\label{lem:cmod-product-collar-model-normal}
Let $k,p\geq0$, let $K$ be a parameter polytope (\lk{definition.11.2.39}{Definition\nobreakspace 11.2.39\null }), let $E\in\Rad_{n,k}(\Delta^p\times K)$, and let $r_1$, $\Theta^E$, and $E^{\mathrm{pc}}$ be as in \lk{construction.15.1.32}{Construction\nobreakspace 15.1.32\null }.
Then $\Theta^E\colon E\xrightarrow{\cong}E^{\mathrm{pc}}$ is a face-preserving stratified PL isomorphism over $\DSt{k}\times\Delta^p\times K$ equal to $\id$ on $\{r\leq r_1\}\cup\{r=1\}$, and $E^{\mathrm{pc}}\in\Norm_{n,k}(\Delta^p\times K)$ with $\partial E^{\mathrm{pc}}=\partial E\times K\in\ProfOp_{n,k}(\Delta^p\times K)$.
\end{lemma}
\begin{proof}[prf:cmod-product-collar-model-normal]
For $n=0$, $\Theta^E=\id$ and $\Rad_{0,k}(\Delta^p\times K)=\Norm_{0,k}(\Delta^p\times K)$ (\lk{definition.15.1.8}{Definition\nobreakspace 15.1.8\null }), so let $n\geq1$.
Put $B=\partial E$.
Since $h_1=r$ on $[r_0,r_1]$ and $h_1=1$ on $[(1+r_1)/2,1]$, \lk{lemma.15.1.28}{Lemma\nobreakspace 15.1.28\null }\lk{section*.1944}{\textup{{\textup  {(v)}}\null }}--\lk{section*.1945}{\textup{{\textup  {(vi)}}\null }} give $\Theta_{h_1,r}=\id$ on $\{r_0\leq r\leq r_1\}\cup\{r=1\}$.
Hence $\Theta^E$ is a face-preserving PL automorphism over $\DSt{k}\times\Delta^p\times K$ equal to $\id$ on $\{r\leq r_1\}\cup\{r=1\}$, and $E^{\mathrm{pc}}=\Theta^E(E)\in\PLStrat$ (\lk{section*.1383}{Lemma\nobreakspace 13.3.3\null \nobreakspace\textup{{\textup  {(iii)}}\null }}).
The family $E^{\mathrm{pc}}$ has interior row charts from $E$ on $\{r<r_1\}$ (\lk{section*.1921}{Definition\nobreakspace 15.1.8\null \nobreakspace\textup{{\textup  {(1)}}\null }}, \lk{corollary.13.4.44}{Corollary\nobreakspace 13.4.44\null }) and from \lk{section*.1949}{Lemma\nobreakspace 15.1.30\null \nobreakspace\textup{{\textup  {(iii)}}\null }} on $\{r_0<r<1\}$, so $(E^{\mathrm{pc}})^\circ$ is flagged-stratified (\lk{corollary.13.4.44}{Corollary\nobreakspace 13.4.44\null }).
Since $E^{\mathrm{pc}}=\Col_1(B)$ on $\{r\geq(1+r_1)/2\}$, it has simultaneous normal collars of width $(1-r_1)/2$ with profiles $B_J^\epsilon\times K$ (\lk{section*.1936}{Lemma\nobreakspace 15.1.25\null \nobreakspace\textup{{\textup  {(i)}}\null }}, \lk{section*.1553}{Theorem\nobreakspace 13.9.1\null \nobreakspace\textup{{\textup  {(iv)}}\null }}).
Hence $E^{\mathrm{pc}}\in\Norm_{n,k}(\Delta^p\times K)$ with $\partial E^{\mathrm{pc}}=B\times K$.
\end{proof}

\begin{proposition}[Normal radial families form a bisimplicial set over $\ProfOp_{n,\bullet,\bullet}$]
\label{prop:cmod-radial-bisimplicial}
Let $k,p\geq0$ and let $K$ be a parameter polytope (\lk{definition.11.2.39}{Definition\nobreakspace 11.2.39\null }).
For every pair of ordinal maps $\alpha\colon[\ell]\to[k]$ and $\sigma\colon[p']\to[p]$, base change along $\abs{\alpha}\times\abs{\sigma}\times\id_K$ carries $\Rad_{n,k}(\Delta^p\times K)$ into $\Rad_{n,\ell}(\Delta^{p'}\times K)$ and commutes with $\partial$.
Hence $\Rad_{n,\bullet,\bullet}$ is a bisimplicial set and $\partial\colon\Rad_{n,\bullet,\bullet}\to\ProfOp_{n,\bullet,\bullet}$ is a map of bisimplicial sets.
\end{proposition}
\begin{proof}[prf:cmod-radial-bisimplicial]
Set $\chi_0=\abs{\alpha}\times\abs{\sigma}$ and $\chi=\chi_0\times\id_K$.
For $n=0$, $\Rad_{0,k}(\Delta^p\times K)=\Norm_{0,k}(\Delta^p\times K)$ and $\ProfOp_{0,k,p}=\{\bullet\}$ (\lk{definition.15.1.8}{Definition\nobreakspace 15.1.8\null }, \lk{convention.15.1.6}{Convention\nobreakspace 15.1.6\null }), so the first assertion follows from \lk{section*.1553}{Theorem\nobreakspace 13.9.1\null \nobreakspace\textup{{\textup  {(iv)}}\null }}.

For the first assertion with $n\geq1$, let $E\in\Rad_{n,k}(\Delta^p\times K)$ have boundary $B=\partial E\in\ProfOp_{n,k,p}$ and a radial collar radius $r_E\in(0,1)$ (\lk{definition.15.1.8}{Definition\nobreakspace 15.1.8\null }).
Choose radii $0<\beta'<\beta<r_0<r_1<1$ with $r_0\geq r_E$ and $1-\beta'$ a common collar width of $B$, and form $\Theta^E$ and $E^{\mathrm{pc}}=\Theta^E(E)$ as in \lk{construction.15.1.32}{Construction\nobreakspace 15.1.32\null }.
By \lk{lemma.15.1.33}{Lemma\nobreakspace 15.1.33\null }, $\Theta^E\colon E\xrightarrow{\cong}E^{\mathrm{pc}}$ is a face-preserving stratified PL isomorphism over $\DSt{k}\times\Delta^p\times K$ equal to $\id$ on $\{r\leq r_1\}\cup\{r=1\}$, and $E^{\mathrm{pc}}\in\Norm_{n,k}(\Delta^p\times K)$.
For every $0\leq m\leq\ell$, write $S_{m,0}=\Row_m^\ell\times\Delta^{p'}$ and $S_m=S_{m,0}\times K$, and put $(\chi_0)_m=\chi_0|_{S_{m,0}}$ and $\chi_m=\chi|_{S_m}=(\chi_0)_m\times\id_K$.

\emph{Step~1: $\chi^*E\in\PLStrat$ is a substratification isomorphic to $\chi^*E^{\mathrm{pc}}$.}
Write $\Theta^E(x,b)=(\Theta^E_{\mathrm{sp}}(x,b),b)$ on $D^n\times\DSt{k}\times\Delta^p\times K$, and define the self-map $\chi^*\Theta^E$ of $D^n\times\DSt{\ell}\times\Delta^{p'}\times K$ by the formula
\[
  (\chi^*\Theta^E)(x,b')=\bigl(\Theta^E_{\mathrm{sp}}(x,\chi(b')),\,b'\bigr).
\]
Its inverse is defined by the same formula from $(\Theta^E)^{-1}$, so $\chi^*\Theta^E$ is a PL automorphism of $D^n\times\DSt{\ell}\times\Delta^{p'}\times K$ over $\DSt{\ell}\times\Delta^{p'}\times K$ that preserves every cubical face, equals $\id$ on $\{r\leq r_1\}\cup\{r=1\}$, and satisfies $(\id_{D^n}\times\chi)\circ(\chi^*\Theta^E)=\Theta^E\circ(\id_{D^n}\times\chi)$.
For every $0\leq m\leq\ell$, put $\Psi_m=(\chi^*\Theta^E)|_{D^n\times S_m}$.
Since $(\Theta^E)^*E^{\mathrm{pc}}=E$ (\lk{section*.1383}{Lemma\nobreakspace 13.3.3\null \nobreakspace\textup{{\textup  {(iii)}}\null }}), \lk{section*.1381}{Lemma\nobreakspace 13.3.3\null \nobreakspace\textup{{\textup  {(i)}}\null }} yields the equalities
\[
  \Psi_m^*\bigl((\id_{D^n}\times\chi_m)^*E^{\mathrm{pc}}\bigr)
  =\bigl(\Theta^E\circ(\id_{D^n}\times\chi_m)\bigr)^*E^{\mathrm{pc}}
  =(\id_{D^n}\times\chi_m)^*E.
\]
Since $\chi^*\Theta^E$ is a homeomorphism preserving every row $D^n\times S_m$ and the pieces of $\chi^*E^{\mathrm{pc}}$ and $\chi^*E$ lie in single rows (\lk{definition.13.3.2}{Definition\nobreakspace 13.3.2\null }), we obtain $(\chi^*\Theta^E)^*(\chi^*E^{\mathrm{pc}})=\chi^*E$ (\lk{section*.1383}{Lemma\nobreakspace 13.3.3\null \nobreakspace\textup{{\textup  {(iii)}}\null }}).
By \lk{section*.1553}{Theorem\nobreakspace 13.9.1\null \nobreakspace\textup{{\textup  {(iv)}}\null }}, $\chi^*E^{\mathrm{pc}}\in\Norm_{n,\ell}(\Delta^{p'}\times K)$, so $\chi^*E^{\mathrm{pc}}$ is a substratification of $D^n\times\DSt{\ell}\times\Delta^{p'}\times K$ (\lk{definition.13.8.7}{Definition\nobreakspace 13.8.7\null }).
By \lk{section*.1383}{Lemma\nobreakspace 13.3.3\null \nobreakspace\textup{{\textup  {(iii)}}\null }}, $\chi^*E\in\PLStrat$ and $\chi^*\Theta^E\colon\chi^*E\xrightarrow{\cong}\chi^*E^{\mathrm{pc}}$ is a face-preserving stratified PL isomorphism over $\DSt{\ell}\times\Delta^{p'}\times K$.
Because $\chi^*\Theta^E$ preserves cubical faces and rows, $\chi^*E$ is a substratification of $D^n\times\DSt{\ell}\times\Delta^{p'}\times K$ relative to cubical faces times rows (\lk{definition.13.2.11}{Definition\nobreakspace 13.2.11\null }).

\emph{Step~2: $(\chi^*E)|_{\{r\geq r_E\}}=(\Col_r(\chi_0^*B)\times K)|_{\{r\geq r_E\}}$.}
By \lk{section*.1922}{Definition\nobreakspace 15.1.8\null \nobreakspace\textup{{\textup  {(2)}}\null }}, $E|_{\{r\geq r_E\}}=(\Col_r(B)\times K)|_{\{r\geq r_E\}}$.
Both $E$ on $D^n\times\DSt{k}\times\Delta^p\times K$ and $\Col_r(B)\times K$ on $\{0<r\leq1\}\times\DSt{k}\times\Delta^p\times K$ refine the rows of $\DSt{k}\times\Delta^p\times K$ (\lk{definition.15.1.8}{Definition\nobreakspace 15.1.8\null }, \lk{construction.15.1.7}{Construction\nobreakspace 15.1.7\null }).
Applying \lk{section*.1384}{Lemma\nobreakspace 13.3.3\null \nobreakspace\textup{{\textup  {(iv)}}\null }} to the inclusions $\{r\geq r_E\}\hookrightarrow D^n$ and $\{r\geq r_E\}\hookrightarrow\{0<r\leq1\}$ gives the equalities
\begin{equations*}[rL]
  (\chi^*E)|_{\{r\geq r_E\}}
  &=\chi^*\bigl(E|_{\{r\geq r_E\}}\bigr)\\
  &=\chi^*\bigl((\Col_r(B)\times K)|_{\{r\geq r_E\}}\bigr)
  =\bigl(\chi^*(\Col_r(B)\times K)\bigr)\big|_{\{r\geq r_E\}}.
\end{equations*}
Since $K$ is a parameter polytope, it is nonempty and convex, hence connected (\lk{definition.11.2.39}{Definition\nobreakspace 11.2.39\null }).
For every $0\leq m\leq\ell$, \lk{section*.1382}{Lemma\nobreakspace 13.3.3\null \nobreakspace\textup{{\textup  {(ii)}}\null }} applied to $\id_{\{0<r\leq1\}}\times(\chi_0)_m$, $\Col_r(B)$, and the trivial partition $\{K\}$ gives the identity
\[
  (\id_{\{0<r\leq1\}}\times\chi_m)^*(\Col_r(B)\times K)
  =\bigl(\id_{\{0<r\leq1\}}\times(\chi_0)_m\bigr)^*\Col_r(B)\times K.
\]
Assembling over every $0\leq m\leq\ell$ (\lk{definition.13.3.2}{Definition\nobreakspace 13.3.2\null }, \lk{notation.13.2.10}{Notation\nobreakspace 13.2.10\null }) and applying \lk{section*.1953}{Lemma\nobreakspace 15.1.31\null \nobreakspace\textup{{\textup  {(iii)}}\null }} gives the equalities
\[
  \chi^*(\Col_r(B)\times K)
  =(\chi_0^*\Col_r(B))\times K
  =\Col_r(\chi_0^*B)\times K
\]
on $\{0<r\leq1\}\times\DSt{\ell}\times\Delta^{p'}\times K$, where $\chi_0^*B\in\ProfOp_{n,\ell,p'}$.
Combining the first and third displays of this step yields the radial-collar identity
\[
  (\chi^*E)|_{\{r\geq r_E\}}=(\Col_r(\chi_0^*B)\times K)|_{\{r\geq r_E\}}.
\]

\emph{Step~3: $(\chi^*E)^\circ$ is flagged-stratified.}
Set $U=\mathring D^n\times\DSt{\ell}\times\Delta^{p'}\times K$, $U_1=\{r<r_1\}\times\DSt{\ell}\times\Delta^{p'}\times K$, $U_{2,0}=\{r_E<r<1\}\times\DSt{\ell}\times\Delta^{p'}$, and $U_2=U_{2,0}\times K$.
Because $0<r_E\leq r_0<r_1<1$, the open subsets $U_1$ and $U_2$ cover $U$.
Since $\chi^*E\in\PLStrat$, open restriction gives $(\chi^*E)^\circ=(\chi^*E)|_U\in\PLStrat$ (\lk{lemma.11.2.36}{Lemma\nobreakspace 11.2.36\null }).

We verify that $(\chi^*E)^\circ|_{U_1}$ is flagged-stratified on $U_1$.
Since $\chi^*\Theta^E=\id$ on $\{r\leq r_1\}\times\DSt{\ell}\times\Delta^{p'}\times K\supseteq U_1$, \lk{section*.1381}{Lemma\nobreakspace 13.3.3\null \nobreakspace\textup{{\textup  {(i)}}\null }} gives the equalities
\[
  (\chi^*E)^\circ|_{U_1}
  =(\chi^*E)|_{U_1}
  =(\chi^*E^{\mathrm{pc}})|_{U_1}
  =(\chi^*E^{\mathrm{pc}})^\circ|_{U_1}.
\]
Since $\chi^*E^{\mathrm{pc}}\in\Norm_{n,\ell}(\Delta^{p'}\times K)$, its interior $(\chi^*E^{\mathrm{pc}})^\circ$ belongs to $\PLStrat$ (\lk{lemma.11.2.36}{Lemma\nobreakspace 11.2.36\null }) and is flagged-stratified on $U$ (\lk{section*.1533}{Definition\nobreakspace 13.8.7\null \nobreakspace\textup{{\textup  {(1)}}\null }}).
Applying \lk{lemma.13.11.15}{Lemma\nobreakspace 13.11.15\null } with dimension threshold~$0$ to $(\chi^*E^{\mathrm{pc}})^\circ$ on the open cover $\{U_1,U_2\}$ of $U$ shows that $(\chi^*E)^\circ|_{U_1}=(\chi^*E^{\mathrm{pc}})^\circ|_{U_1}$ is flagged-stratified on $U_1$.

We next verify that $(\chi^*E)^\circ|_{U_2}$ is flagged-stratified on $U_2$.
Since $U_2\subseteq U\cap(\{r\geq r_E\}\times\DSt{\ell}\times\Delta^{p'}\times K)$, Step~2 and \lk{section*.1381}{Lemma\nobreakspace 13.3.3\null \nobreakspace\textup{{\textup  {(i)}}\null }} give $(\chi^*E)^\circ|_{U_2}=(\Col_r(\chi_0^*B)\times K)|_{U_2}$.
By \lk{section*.1382}{Lemma\nobreakspace 13.3.3\null \nobreakspace\textup{{\textup  {(ii)}}\null }} for the inclusion $U_{2,0}\hookrightarrow\{0<r\leq1\}\times\DSt{\ell}\times\Delta^{p'}$ and the connected space $K$, this restriction equals $\Col_r(\chi_0^*B)|_{U_{2,0}}\times K$.
Moreover, $(\chi^*E)^\circ|_{U_2}$ belongs to $\PLStrat$ (\lk{lemma.11.2.36}{Lemma\nobreakspace 11.2.36\null }) with the frontier order (\lk{corollary.11.2.32}{Corollary\nobreakspace 11.2.32\null }), and each of its pieces is a nonempty connected subset of a single stratum of $(\mathring D^n\times\DSt{\ell}\times\Delta^{p'}\times K)|_{U_2}$, so it is a substratification of $(\mathring D^n\times\DSt{\ell}\times\Delta^{p'}\times K)|_{U_2}$ (\lk{definition.13.2.11}{Definition\nobreakspace 13.2.11\null }).
Fix $0\leq m\leq\ell$ and a point $(x_0,T_0,q_0,u_0)\in\{r_E<r<1\}\times S_m$.
Put $\mathcal C_0=\Col_r(\chi_0^*B)|_{\{r_E<r<1\}\times S_{m,0}}$.
By \lk{section*.1381}{Lemma\nobreakspace 13.3.3\null \nobreakspace\textup{{\textup  {(i)}}\null }} and \lk{section*.1382}{Lemma\nobreakspace 13.3.3\null \nobreakspace\textup{{\textup  {(ii)}}\null }}, the row restriction of $(\chi^*E)^\circ|_{U_2}$ over $S_m$ is $\mathcal C_0\times K$.
By the radial case of \lk{lemma.15.1.30}{Lemma\nobreakspace 15.1.30\null } with $r_*=r_E$ (\lk{section*.1949}{Lemma\nobreakspace 15.1.30\null \nobreakspace\textup{{\textup  {(iii)}}\null }}), the partition $\mathcal C_0$ admits a row chart at $(x_0,T_0,q_0)$ of some spatial dimension $0\leq d\leq n$ over $S_{m,0}$,
\[
  \varphi_0\colon V_0\times\Cone(L)\xrightarrow{\;\cong\;}W_0\subseteq\{r_E<r<1\}\times S_{m,0}.
\]
Let $A_0$ be the piece of $\mathcal C_0$ containing $(x_0,T_0,q_0)$, so that $\varphi_0(V_0\times\{0\})=A_0\cap W_0$ and the piece of $\mathcal C_0\times K$ containing $(x_0,T_0,q_0,u_0)$ is $A=A_0\times K$ (\lk{notation.13.2.10}{Notation\nobreakspace 13.2.10\null }).
Set $V=V_0\times K\subseteq\R^d\times S_m$ and $W=W_0\times K\subseteq\{r_E<r<1\}\times S_m$, and define the map
\[
  \varphi\colon V\times\Cone(L)\longrightarrow W,
  \qquad
  \varphi\bigl((v_0,u),\nu\bigr)=\bigl(\varphi_0(v_0,\nu),\,u\bigr).
\]
Because $K$ is connected, $V$ is connected and relatively open in $\R^d\times S_m$, and $W$ is an open neighbourhood of $(x_0,T_0,q_0,u_0)$ in $\{r_E<r<1\}\times S_m$.
Because $\varphi_0$ is a cone chart over $V_0$ in $\R^n\times S_{m,0}=\R^{n-d}\times(\R^d\times S_{m,0})$, the map $\varphi$ is a PL homeomorphism over $V$ in the splitting $\R^n\times S_m=\R^{n-d}\times(\R^d\times S_m)$.
By \lk{section*.1382}{Lemma\nobreakspace 13.3.3\null \nobreakspace\textup{{\textup  {(ii)}}\null }}, the restriction of $\mathcal C_0\times K$ to $W$ is $\mathcal C_0|_{W_0}\times K$, whose pieces are the products $C\times K$ for pieces $C$ of $\mathcal C_0|_{W_0}$.
Since $\varphi_0$ is a row chart, those pieces $C$ are the sets $\varphi_0(V_0\times Z)$ as $Z$ ranges over the pieces of $\Cone(L)$, so the sets $\varphi(V\times Z)=\varphi_0(V_0\times Z)\times K$ are the pieces of $(\mathcal C_0\times K)|_W$.
Moreover, the image of $V\times\{0\}$ satisfies the equalities
\[
  \varphi(V\times\{0\})
  =\varphi_0(V_0\times\{0\})\times K
  =(A_0\cap W_0)\times K
  =A\cap W.
\]
Hence $\varphi$ is a row chart of $\mathcal C_0\times K$ at $(x_0,T_0,q_0,u_0)$ of spatial dimension $d$ over $S_m$ (\lk{definition.13.2.16}{Definition\nobreakspace 13.2.16\null }, \lk{definition.11.2.44}{Definition\nobreakspace 11.2.44\null }).
By \lk{corollary.13.4.44}{Corollary\nobreakspace 13.4.44\null }, $(\chi^*E)^\circ|_{U_2}$ is flagged-stratified on $U_2$.

Since $(\chi^*E)^\circ\in\PLStrat$ and its restrictions to both sets of the open cover $\{U_1,U_2\}$ of $U$ are flagged-stratified, \lk{lemma.13.11.15}{Lemma\nobreakspace 13.11.15\null } with dimension threshold~$0$ shows that $(\chi^*E)^\circ$ is flagged-stratified on $U$.
Combined with Step~1 and Step~2, this gives $\chi^*E\in\Rad_{n,\ell}(\Delta^{p'}\times K)$ with radial collar radius $r_E$ and boundary $\partial(\chi^*E)=\chi_0^*B=\chi_0^*(\partial E)$ (\lk{definition.15.1.8}{Definition\nobreakspace 15.1.8\null }).

Specializing the first assertion to $K=\{\bullet\}$ (\lk{definition.15.1.8}{Definition\nobreakspace 15.1.8\null }) and applying functoriality of base change (\lk{section*.1384}{Lemma\nobreakspace 13.3.3\null \nobreakspace\textup{{\textup  {(iv)}}\null }}, \lk{section*.1383}{Lemma\nobreakspace 13.3.3\null \nobreakspace\textup{{\textup  {(iii)}}\null }}) shows that $\Rad_{n,\bullet,\bullet}$ is a bisimplicial set and that $\partial\colon\Rad_{n,\bullet,\bullet}\to\ProfOp_{n,\bullet,\bullet}$ is a map of bisimplicial sets.
\end{proof}

\begin{definition}[Radial cone families]
\label{def:cmod-radial-cone-families}
For $p\geq0$, let $(\Cone^{\mathrm{rad}}_n)_p\subseteq\Rad_{n,0,p}$ consist of the families whose vertex fibres over every vertex of $\Delta^p$ are face-marked abstract cones (\lk{definition.15.1.11}{Definition\nobreakspace 15.1.11\null }).
By \lk{proposition.15.1.34}{Proposition\nobreakspace 15.1.34\null }, external ordinal pullbacks send vertex fibres to vertex fibres, so $\Cone^{\mathrm{rad}}_n\subseteq\Rad_{n,0}$ is a simplicial subset.
\end{definition}

The simplicial subset $\Cone^{\mathrm{rad}}_n\subseteq\Rad_{n,0}$ is the radial counterpart of $\Cone^{\mathrm{nor}}_n\subseteq\Norm_{n,0}$ (\lk{definition.14.7.3}{Definition\nobreakspace 14.7.3\null }).

\begin{corollary}[Normal radial families split]
\label{cor:cmod-radial-splitting}
Let $k,p\geq0$, let $K$ be a parameter polytope (\lk{definition.11.2.39}{Definition\nobreakspace 11.2.39\null }), let $E\in\Rad_{n,k}(\Delta^p\times K)$, and let $z_*\in\Delta^p\times K$.
Then there exists a face-preserving stratified PL isomorphism $G\colon E|_{z_*}\times\Delta^p\times K\xrightarrow{\cong}E$ over $\DSt{k}\times\Delta^p\times K$ with $G(-,z_*)=\id$.
\end{corollary}
\begin{proof}[prf:cmod-radial-splitting]
Form $\Theta^E\colon E\xrightarrow{\cong}E^{\mathrm{pc}}\in\Norm_{n,k}(\Delta^p\times K)$ by \lk{lemma.15.1.33}{Lemma\nobreakspace 15.1.33\null }.
Let $G^{\mathrm{pc}}\colon E^{\mathrm{pc}}|_{z_*}\times\Delta^p\times K\xrightarrow{\cong}E^{\mathrm{pc}}$ be the normalized external splitting of $E^{\mathrm{pc}}$ at $z_*$ (\lk{section*.1556}{Proposition\nobreakspace 13.10.1\null \nobreakspace\textup{{\textup  {(i)}}\null }}).
Then $G=(\Theta^E)^{-1}\circ G^{\mathrm{pc}}\circ(\Theta^E|_{z_*}\times\id)$ is a face-preserving stratified PL isomorphism $E|_{z_*}\times\Delta^p\times K\xrightarrow{\cong}E$ over $\DSt{k}\times\Delta^p\times K$ with $G(-,z_*)=\id$.
\end{proof}

\begin{lemma}[Face-marked abstract cones have a unique interior vertex]
\label{lem:cmod-cone-interior-vertex}
Every face-marked abstract cone $E_0$ (\lk{definition.15.1.11}{Definition\nobreakspace 15.1.11\null }) has a unique $0$-dimensional stratum in $\mathring D^n$.
For $k,p\geq0$, $E\in\Rad_{n,k,p}$ with $e_0^*E\in(\Cone^{\mathrm{rad}}_n)_p$ (\lk{definition.15.1.35}{Definition\nobreakspace 15.1.35\null }), and a radial collar radius $r_E\in(0,1)$ of $E$ (\lk{definition.15.1.8}{Definition\nobreakspace 15.1.8\null }), the family $e_0^*E$ has a unique stratum in $\mathring D^n\times\Delta^p$ of relative spatial dimension~$0$, and this stratum lies in $\{r<r_E\}\times\{0\}\times\Delta^p$.
\end{lemma}
\begin{proof}[prf:cmod-cone-interior-vertex]
Let $g$ be a PL homeomorphism of $D^n$ preserving every closed face and carrying the pieces of $\operatorname{RAtom}(\partial E_0)$ onto those of $E_0$.
The strata of $\operatorname{RAtom}(\partial E_0)$ in $\mathring D^n$ are $\{0\}$ and the pieces of $\Col_r(\partial E_0)$ in $\{0<r<1\}$ (\lk{construction.15.1.10}{Construction\nobreakspace 15.1.10\null }).
The latter have dimension at least~$1$ by \lk{section*.1948}{Lemma\nobreakspace 15.1.30\null \nobreakspace\textup{{\textup  {(ii)}}\null }}.
Since $g$ preserves $\partial D^n$ and dimensions of strata, $\{g(0)\}$ is the unique $0$-dimensional stratum of $E_0$ in $\mathring D^n$.

Let $E\in\Rad_{n,k,p}$ with $e_0^*E\in(\Cone^{\mathrm{rad}}_n)_p$ and radial collar radius $r_E$, and let $v$ be a vertex of $\Delta^p$.
By \lk{corollary.15.1.36}{Corollary\nobreakspace 15.1.36\null }, there is a face-preserving stratified PL isomorphism $G\colon(e_0^*E)|_v\times\Delta^p\xrightarrow{\cong}e_0^*E$ over $\Delta^p$.
The fibre $(e_0^*E)|_v$ is a face-marked abstract cone (\lk{definition.15.1.35}{Definition\nobreakspace 15.1.35\null }), so it has a unique $0$-dimensional stratum $\{o\}$ in $\mathring D^n$.
Hence $G(\{o\}\times\Delta^p)$ is the unique stratum of $e_0^*E$ in $\mathring D^n\times\Delta^p$ of relative spatial dimension~$0$.
On $\{r_E\leq r<1\}$, $e_0^*E$ equals $\Col_r(e_0^*\partial E)$ (\lk{section*.1953}{Lemma\nobreakspace 15.1.31\null \nobreakspace\textup{{\textup  {(iii)}}\null }}).
The radial trivialization $\Theta_r$ identifies the pieces of this restriction with the products $U\times[r_E,1)$ for $U\in\Ang(e_0^*\partial E)$ over $\Delta^p$ (\lk{section*.1945}{Lemma\nobreakspace 15.1.28\null \nobreakspace\textup{{\textup  {(vi)}}\null }}).
Hence every stratum of $e_0^*E$ that meets $\{r_E\leq r<1\}$ contains an arc in a fibre over $\Delta^p$.
Since $G(\{o\}\times\Delta^p)$ meets each of these fibres in one point, it lies in $\{r<r_E\}\times\{0\}\times\Delta^p$.
\end{proof}

\begin{lemma}[Radial atoms are closed radial cones]
\label{lem:cmod-radial-atom-cone}
Let $n\geq1$.
For every $B\in\ProfOp_{n,0,0}$, the radial atom $\operatorname{RAtom}(B)$ (\lk{construction.15.1.10}{Construction\nobreakspace 15.1.10\null }) equals the closed radial cone $\overline\Cone_{D^n}(\Ang(B))$ of \lk{construction.14.7.1}{Construction\nobreakspace 14.7.1\null }.
\end{lemma}
\begin{proof}[prf:cmod-radial-atom-cone]
Let $B\in\ProfOp_{n,0,0}$.
Both partitions have the piece $\{0\}$, so we compare them on $\{0<r<1\}$ and on $\{r=1\}$.

On $\{0<r<1\}$, the pieces of $\overline\Cone_{D^n}(\Ang(B))$ are the sets $\{x:0<r<1,\ x/r\in U\}$ for $U\in\Ang(B)$.
For $k=p=0$, the radial sampling map of \lk{construction.15.1.5}{Construction\nobreakspace 15.1.5\null } is $\Phi_r(x)=x/r$, so the pieces of $\operatorname{RAtom}(B)$ are the connected components of these sets.
Each of these sets is homeomorphic to $U\times(0,1)$ via $x\mapsto(x/r,r)$, and $U$ is connected (\lk{section*.1620}{Lemma\nobreakspace 13.12.2\null \nobreakspace\textup{{\textup  {(i)}}\null }}, \lk{section*.1296}{Proposition\nobreakspace 11.2.31\null \nobreakspace\textup{{\textup  {(i)}}\null }}).
Hence the two partitions agree on $\{0<r<1\}$.

On $\{r=1\}$, $\operatorname{RAtom}(B)$ equals $\partial_{\mathrm{mk}}(B)$ (\lk{construction.15.1.7}{Construction\nobreakspace 15.1.7\null }).
Let $(J,\epsilon)\in\mathcal F_n$, let $\delta$ be a common collar width of $B$ (\lk{lemma.13.8.15}{Lemma\nobreakspace 13.8.15\null }), and put $V=U_J^\epsilon(\partial,\delta)$ (\lk{notation.13.8.1}{Notation\nobreakspace 13.8.1\null }).
Since $\mathring D^n_{J,\epsilon}\subseteq V$, the pieces of $\overline\Cone_{D^n}(\Ang(B))$ in $\mathring D^n_{J,\epsilon}$ are the connected components of the intersections of $\mathring D^n_{J,\epsilon}$ with the pieces of $\Ang(B)|_V$ (\lk{section*.1381}{Lemma\nobreakspace 13.3.3\null \nobreakspace\textup{{\textup  {(i)}}\null }}).
By \lk{section*.1621}{Lemma\nobreakspace 13.12.2\null \nobreakspace\textup{{\textup  {(ii)}}\null }}, these intersections are the sets $\kappa_J^\epsilon(S_0\times\{0\})$ for the strata $S_0$ of $(B_J^\epsilon)^\circ$.
They are connected, and they are the pieces of $\partial_{\mathrm{mk}}(B)$ in $\mathring D^n_{J,\epsilon}$ (\lk{section*.1617}{Construction\nobreakspace 13.12.1\null \nobreakspace\textup{{\textup  {(1)}}\null }}).
Hence the two partitions agree on $\{r=1\}$.
\end{proof}

\begin{corollary}[Geometric atoms are the diagrams whose normal model is a face-marked abstract cone]
\label{cor:cmod-geometric-atom-normal-model}
A diagram $Y\in\Past(\FlagR{n})$ is a geometric atom (\lk{definition.14.7.2}{Definition\nobreakspace 14.7.2\null }) if and only if its normal model $\widehat Y\in\Norm_{n,0,0}$ (\lk{theorem.13.8.11}{Theorem\nobreakspace 13.8.11\null }) is a face-marked abstract cone (\lk{definition.15.1.11}{Definition\nobreakspace 15.1.11\null }).
\end{corollary}
\begin{proof}[prf:cmod-geometric-atom-normal-model]
Suppose $n=0$.
The only stratum of $Y$ is the point $0$, so $Y$ is a geometric atom.
The partitions $\widehat Y$ and $\operatorname{RAtom}(\partial\widehat Y)$ both consist of the piece $\{0\}$ (\lk{definition.13.8.7}{Definition\nobreakspace 13.8.7\null }, \lk{construction.15.1.10}{Construction\nobreakspace 15.1.10\null }), so $\widehat Y$ is a face-marked abstract cone.

Suppose $n\geq1$.
Since $\operatorname{int}(\widehat Y)=Y$ (\lk{theorem.13.8.11}{Theorem\nobreakspace 13.8.11\null }), \lk{section*.1785}{Theorem\nobreakspace 14.7.19\null \nobreakspace\textup{{\textup  {(iii)}}\null }} for $\widehat Y$ and the slicing tree with the single node $D^n$ shows that $Y$ is a geometric atom if and only if $\widehat Y$ admits a signed-face-preserving stratified PL isomorphism $\overline\Cone_{D^n}(\Ang(\partial\widehat Y))\xrightarrow{\cong}\widehat Y$.
Since $\operatorname{RAtom}(\partial\widehat Y)=\overline\Cone_{D^n}(\Ang(\partial\widehat Y))$ (\lk{lemma.15.1.38}{Lemma\nobreakspace 15.1.38\null }) and the proper closed faces of $D^n$ are its signed faces, this holds if and only if $\widehat Y$ is a face-marked abstract cone (\lk{definition.15.1.11}{Definition\nobreakspace 15.1.11\null }).
\end{proof}

\begin{construction}[Radial extension]
\label{con:cmod-radial-extension}
Let $X$ be a subset of a real vector space star-shaped from $0$, let $g\colon X\to[0,1]$ be a positively homogeneous PL function with $g^{-1}(0)=\{0\}$ and unit sphere $S_g=g^{-1}(1)$ such that $v/g(v)\in S_g$ for every $v\in X\setminus\{0\}$ and $\mu\omega\in X$ for every $\omega\in S_g$ and $\mu\in[0,1]$.
For a map $b\colon S_g\to S_g$, the \emph{radial extension} of $b$ with respect to $g$ is the map $\Cone_g(b)\colon X\to X$ given by
\[
  \Cone_g(b)(v)=
  \left\{\begin{equations*}[l'l][t]
    g(v)\,b\bigl(v/g(v)\bigr), & v\neq0,\\
    0, & v=0.
  \end{equations*}\right.
\]
On $X=D^n$ with $g=r$ and $S_r=\partial D^n$ (\lk{convention.15.1.1}{Convention\nobreakspace 15.1.1\null }), write $\Cone(b)=\Cone_r(b)\colon D^n\to D^n$.
\end{construction}

The same conical extension from the centre of a ball proves the Alexander trick \cite[{proof of Proposition~3.22(i), Fig.~25}]{RS72}.

\begin{lemma}[Radial extensions of boundary isomorphisms match radial atoms]
\label{lem:cmod-radial-extension-atoms}
Let $\phi\colon E_0\xrightarrow{\cong}E'_0$ be a face-preserving stratified PL isomorphism with $E_0,E'_0\in\Norm_{n,0,0}\cup\Rad_{n,0,0}$, and put $b=\phi|_{\partial D^n}$.
Then $\Cone(b)$ (\lk{construction.15.1.40}{Construction\nobreakspace 15.1.40\null }) is a face-preserving PL automorphism of $D^n$ satisfying
\[
  \Cone(b)\bigl(\operatorname{RAtom}(\partial E_0)\bigr)=\operatorname{RAtom}(\partial E'_0).
\]
\end{lemma}
\begin{proof}[prf:cmod-radial-extension-atoms]
If $n=0$, then $\Cone(b)=\id_{D^0}$ and both radial atoms have the single piece $\{0\}$, so let $n\geq1$.
The boundary restriction $b$ satisfies $b(\partial_{\mathrm{mk}}(\partial E_0))=\partial_{\mathrm{mk}}(\partial E'_0)$, and hence $b(\Ang(\partial E_0))=\Ang(\partial E'_0)$ (\lk{proposition.13.12.3}{Proposition\nobreakspace 13.12.3\null }).
Take $F=b$, $\widehat B=[0,1]\times\Delta^0$, $h(t,q)=t$, and $\omega=0$ in \lk{hypothesis.15.1.15}{Hypothesis\nobreakspace 15.1.15\null }.
Since $\norm{b(u)}_\infty=\norm{b^{-1}(u)}_\infty=1$ for every $u\in\partial D^n$, the homogeneous evaluations of $b$ and $b^{-1}$ preserve the graph of $\eta(x)=\norm{x}_\infty$ on $M=D^n$.
By \lk{section*.1926}{Lemma\nobreakspace 15.1.16\null \nobreakspace\textup{{\textup  {(ii)}}\null }}, \lk{lemma.15.1.17}{Lemma\nobreakspace 15.1.17\null }, and \lk{lemma.15.1.18}{Lemma\nobreakspace 15.1.18\null }, $\Cone(b)$ is therefore a face-preserving PL automorphism of $D^n$ with $\Cone(b)(\operatorname{RAtom}(\partial E_0))=\operatorname{RAtom}(\partial E'_0)$.
\end{proof}

\begin{proposition}[Face-preserving isomorphisms preserve face-marked abstract cones]
\label{prop:cmod-cone-invariance}
Let $\phi\colon E_0\xrightarrow{\cong}E'_0$ be a face-preserving stratified PL isomorphism with $E_0,E'_0\in\Norm_{n,0,0}\cup\Rad_{n,0,0}$.
If $E_0$ is a face-marked abstract cone (\lk{definition.15.1.11}{Definition\nobreakspace 15.1.11\null }), then so is $E'_0$.
\end{proposition}
\begin{proof}[prf:cmod-cone-invariance]
Put $b=\phi|_{\partial D^n}$, and let $g$ be a face-preserving PL homeomorphism of $D^n$ with $g(\operatorname{RAtom}(\partial E_0))=E_0$.
By \lk{lemma.15.1.41}{Lemma\nobreakspace 15.1.41\null }, $\Cone(b)$ is a face-preserving PL automorphism of $D^n$ with $\Cone(b)(\operatorname{RAtom}(\partial E_0))=\operatorname{RAtom}(\partial E'_0)$.
Hence $\phi\circ g\circ\Cone(b)^{-1}$ is a face-preserving PL homeomorphism of $D^n$ carrying $\operatorname{RAtom}(\partial E'_0)$ onto $E'_0$, so $E'_0$ is a face-marked abstract cone.
\end{proof}

\begin{definition}[Valid collar widths]
\label{def:cmod-valid-width}
Let $k,p\geq0$, let $\varepsilon\in(0,1/16)$, and form collars with $\beta'=1-8\varepsilon$, $\beta=1-6\varepsilon$, and $r_0=1-4\varepsilon$ (\lk{construction.15.1.7}{Construction\nobreakspace 15.1.7\null }).
\begin{enumerate}[label=\textup{(\arabic*)}]
  \item\ilb{item:cmod-valid-width-normal} The width $\varepsilon$ is \emph{valid} for $E\in\Norm_{n,k,p}$ (\lk{definition.13.8.7}{Definition\nobreakspace 13.8.7\null }) if $8\varepsilon$ is a common collar width of $\partial E$ (\lk{definition.13.8.14}{Definition\nobreakspace 13.8.14\null }, \lk{convention.15.1.6}{Convention\nobreakspace 15.1.6\null }) and $E=\Col_1(\partial E)$ on $\{r\geq1-4\varepsilon\}$.
  \item\ilb{item:cmod-valid-width-radial} The width $\varepsilon$ is \emph{valid} for $E\in\Rad_{n,k,p}$ (\lk{definition.15.1.8}{Definition\nobreakspace 15.1.8\null }) if $8\varepsilon$ is a common collar width of $\partial E$ and $E=\Col_r(\partial E)$ on $\{r\geq1-4\varepsilon\}$.
\end{enumerate}
\end{definition}

\begin{construction}[Width resolutions]
\label{con:cmod-width-resolution}
Let $k\geq0$ and $Y\in\{\Norm,\Rad\}$.
Let $Y^{\mathrm{wd}}_{n,k}$ be the diagonal of the bisimplicial set whose $(p,s)$-simplices are the pairs
\[
  (E,\;\varepsilon_0\geq\cdots\geq\varepsilon_s>0)
\]
with $E\in Y_{n,k,p}$ and $\varepsilon_0$ valid for $E$ (\lk{definition.15.1.43}{Definition\nobreakspace 15.1.43\null }).
Ordinal maps in the directions $k$ and $p$ act on $E$ by base change, and those in the direction $s$ act on $\varepsilon_*$ by reindexing.
Let $\pi_Y\colon Y^{\mathrm{wd}}_{n,k}\to Y_{n,k}$ forget $\varepsilon_*$.
For $n\geq1$, set $\Cone^{\mathrm{wd}}_n=\pi_{\Norm,0}^{-1}(\Cone^{\mathrm{nor}}_n)\subseteq\Norm^{\mathrm{wd}}_{n,0}$ (\lk{definition.14.7.3}{Definition\nobreakspace 14.7.3\null }).
\end{construction}

\begin{construction}[Width-parametrized collar changes]
\label{con:cmod-width-collar-change}
Let $k,p\geq0$, let $Y\in\{\Norm,\Rad\}$, and let $(E,\varepsilon_*)\in(Y^{\mathrm{wd}}_{n,k})_p$ (\lk{construction.15.1.44}{Construction\nobreakspace 15.1.44\null }).
Set $e(q)=\sum_{j=0}^p q_j\varepsilon_j\in[\varepsilon_p,\varepsilon_0]$ for $q\in\Delta^p$, and define the radius functions on $[1-4\varepsilon_0,1]\times\Delta^p$ (\lk{definition.15.1.2}{Definition\nobreakspace 15.1.2\null })
\[
  h_e(r,q)=\min\bigl\{1,\;r+2(1-e(q)-r)_+\bigr\},
  \qquad
  \check h_e(r,q)=\max\bigl\{r,\;1-2(1-e(q)-r)_+\bigr\}.
\]
Using the extended collar change of \lk{notation.15.1.29}{Notation\nobreakspace 15.1.29\null } at $r_0=1-4\varepsilon_0$, define:
\begin{enumerate}[label=\textup{(\arabic*)}]
  \item for $Y=\Norm$, $\operatorname{ch}_{\Norm\to\Rad}(E,\varepsilon_*)=\overline\Theta_{h_e,1}(E)$;
  \item for $Y=\Rad$, $\operatorname{ch}_{\Rad\to\Norm}(E,\varepsilon_*)=\overline\Theta_{\check h_e,r}(E)$.
\end{enumerate}
\end{construction}

\begin{lemma}[Collar changes within a valid width]
\label{lem:cmod-valid-collar-change}
Let $k,p\geq0$, let $(Y,d)\in\{(\Norm,1),(\Rad,r)\}$, and let $\varepsilon$ be valid for $E\in Y_{n,k,p}$ (\lk{definition.15.1.43}{Definition\nobreakspace 15.1.43\null }).
Let $g$ be a radius function on $[1-4\varepsilon,1]\times\Delta^p$ (\lk{definition.15.1.2}{Definition\nobreakspace 15.1.2\null }) with $g=d$ on $[1-4\varepsilon,1-2\varepsilon]$, and form the extended collar change $\overline\Theta_{g,d}$ of \lk{notation.15.1.29}{Notation\nobreakspace 15.1.29\null } at $r_0=1-4\varepsilon$.
\begin{enumerate}[label=\textup{(\roman*)}]
  \item\ilb{item:cmod-valid-collar-change-values} The partition $\overline\Theta_{g,d}(E)$ is the unique object of $\PLStrat$ on $D^n\times\DSt{k}\times\Delta^p$ that equals $E$ on $\{r\leq1-2\varepsilon\}$ and $\Col_g(\partial E)$ on $\{r\geq1-4\varepsilon\}$.
  \item\ilb{item:cmod-valid-collar-change-family} Let $0<\delta\leq4\varepsilon$.
  If $g=1$ on $[1-\delta,1]$, then $\overline\Theta_{g,d}(E)\in\Norm_{n,k,p}$; if $g=r$ on $[1-\delta,1]$, then $\overline\Theta_{g,d}(E)\in\Rad_{n,k,p}$.
  In both cases, $\partial\,\overline\Theta_{g,d}(E)=\partial E$.
  \item\ilb{item:cmod-valid-collar-change-base-change} Let $\alpha\colon[\ell]\to[k]$ and $\sigma\colon[p']\to[p]$ be ordinal maps, put $\chi=\abs{\alpha}\times\abs{\sigma}$, and let $\varepsilon'\in(0,\varepsilon]$ be valid for $\chi^*E$.
  If $\widetilde g(r,q')=g(r,\abs{\sigma}q')$ equals $d$ on $[1-4\varepsilon,1-2\varepsilon']\times\Delta^{p'}$, then
  \[
    \chi^*\bigl(\overline\Theta_{g,d}(E)\bigr)=\overline\Theta_{g',d}(\chi^*E),
    \qquad
    g'=\widetilde g|_{[1-4\varepsilon',1]\times\Delta^{p'}}.
  \]
\end{enumerate}
\end{lemma}
\begin{proof}[prf:cmod-valid-collar-change]
For $n=0$, every extended collar change is the identity and $\Rad_{0,k,p}=\Norm_{0,k,p}$ (\lk{definition.15.1.8}{Definition\nobreakspace 15.1.8\null }), so let $n\geq1$.
Put $B=\partial E$ and $F=\overline\Theta_{g,d}(E)$.

\emph{Assertion~\lk{section*.1965}{\textup{{\textup  {(i)}}\null }}.}
By validity, $E=\Col_d(B)$ on $\{r\geq1-4\varepsilon\}$.
By \lk{section*.1944}{Lemma\nobreakspace 15.1.28\null \nobreakspace\textup{{\textup  {(v)}}\null }} and \lk{section*.1945}{Lemma\nobreakspace 15.1.28\null \nobreakspace\textup{{\textup  {(vi)}}\null }}, $\overline\Theta_{g,d}$ is a face-preserving PL automorphism over $\DSt{k}\times\Delta^p$ that preserves $r$, equals $\id$ on $\{r\leq1-2\varepsilon\}$, and maps $\Col_d(B)$ onto $\Col_g(B)$ on $\{r\geq1-4\varepsilon\}$.
Hence $F$ belongs to $\PLStrat$ (\lk{section*.1383}{Lemma\nobreakspace 13.3.3\null \nobreakspace\textup{{\textup  {(iii)}}\null }}) and has the two asserted restrictions.
Since strata of objects of $\PLStrat$ are connected and locally connected (\lk{section*.1296}{Proposition\nobreakspace 11.2.31\null \nobreakspace\textup{{\textup  {(i)}}\null }}), these restrictions determine $F$ by \lk{lemma.13.3.5}{Lemma\nobreakspace 13.3.5\null } on the open cover $\{\{r<1-2\varepsilon\},\{r>1-4\varepsilon\}\}$.

\emph{Assertion~\lk{section*.1966}{\textup{{\textup  {(ii)}}\null }}.}
By~\lk{section*.1965}{\textup{{\textup  {(i)}}\null }}, $F^\circ$ has row charts from $E$ on $\{r<1-2\varepsilon\}$ (\lk{section*.1533}{Definition\nobreakspace 13.8.7\null \nobreakspace\textup{{\textup  {(1)}}\null }}, \lk{section*.1921}{Definition\nobreakspace 15.1.8\null \nobreakspace\textup{{\textup  {(1)}}\null }}) and from \lk{section*.1949}{Lemma\nobreakspace 15.1.30\null \nobreakspace\textup{{\textup  {(iii)}}\null }} on $\{1-4\varepsilon<r<1\}$, so it is flagged-stratified (\lk{corollary.13.4.44}{Corollary\nobreakspace 13.4.44\null }).
If $g=r$ on $[1-\delta,1]$, then $F=\Col_r(B)$ on $\{r\geq1-\delta\}$ (\lk{section*.1952}{Lemma\nobreakspace 15.1.31\null \nobreakspace\textup{{\textup  {(ii)}}\null }}), so $F\in\Rad_{n,k,p}$ and $\partial F=B$.
If $g=1$ on $[1-\delta,1]$, then $F=\Col_1(B)$ on $\{r\geq1-\delta\}$, so $F$ admits uniform facet collars of width $\delta$ with collar profiles $B_J^\epsilon$ (\lk{section*.1936}{Lemma\nobreakspace 15.1.25\null \nobreakspace\textup{{\textup  {(i)}}\null }}).
Hence $F\in\Norm_{n,k,p}$ and $\partial F=B$.

\emph{Assertion~\lk{section*.1967}{\textup{{\textup  {(iii)}}\null }}.}
The pullback of $\overline\Theta_{g,d}$ along $\chi$ is a PL automorphism carrying $\chi^*E$ onto $\chi^*F$, so $\chi^*F\in\PLStrat$.
On $\{r\geq1-4\varepsilon\}$, \lk{section*.1953}{Lemma\nobreakspace 15.1.31\null \nobreakspace\textup{{\textup  {(iii)}}\null }} gives $\chi^*E=\Col_d(\chi^*B)$ and $\chi^*F=\Col_{\widetilde g}(\chi^*B)$.
The collar change $\Theta_{\widetilde g,d}$ carries the first collar onto the second and equals $\id$ on $\{\widetilde g=d\}$ (\lk{section*.1944}{Lemma\nobreakspace 15.1.28\null \nobreakspace\textup{{\textup  {(v)}}\null }}).
Together with~\lk{section*.1965}{\textup{{\textup  {(i)}}\null }}, this gives $\chi^*F=\chi^*E$ on $\{r\leq1-2\varepsilon'\}$.
On $\{r\geq1-4\varepsilon'\}$, we have $\chi^*F=\Col_{g'}(\chi^*B)$ (\lk{section*.1952}{Lemma\nobreakspace 15.1.31\null \nobreakspace\textup{{\textup  {(ii)}}\null }}, \lk{section*.1951}{Lemma\nobreakspace 15.1.31\null \nobreakspace\textup{{\textup  {(i)}}\null }}).
By~\lk{section*.1965}{\textup{{\textup  {(i)}}\null }} for $\chi^*E$ and $\varepsilon'$, these two restrictions characterize $\overline\Theta_{g',d}(\chi^*E)$.
\end{proof}

\begin{lemma}[Width resolutions and collar changes are bisimplicial over boundary profiles]
\label{lem:cmod-width-resolution-bisimplicial}
Let the width resolutions and collar changes be as in \lk{construction.15.1.44}{Construction\nobreakspace 15.1.44\null } and \lk{construction.15.1.45}{Construction\nobreakspace 15.1.45\null }.
\begin{enumerate}[label=\textup{(\roman*)}]
  \item\ilb{item:cmod-width-resolution-valid-widths} For every $k,p\geq0$ and every $E$ in $\Norm_{n,k,p}$ or $\Rad_{n,k,p}$, the valid widths for $E$ form a nonempty downward closed subset of $(0,1/16)$.
  For every pair of ordinal maps $\alpha\colon[\ell]\to[k]$ and $\sigma\colon[p']\to[p]$, every valid width for $E$ is valid for $(\abs{\alpha}\times\abs{\sigma})^*E$.
  \item\ilb{item:cmod-width-resolution-maps} $\Norm^{\mathrm{wd}}_{n,\bullet,\bullet}$ and $\Rad^{\mathrm{wd}}_{n,\bullet,\bullet}$ are bisimplicial sets, and
  \begin{equations*}[c]
    \Norm_{n,\bullet,\bullet}
    \xleftarrow{\;\pi_{\Norm}\;}
    \Norm^{\mathrm{wd}}_{n,\bullet,\bullet}
    \xrightarrow{\;\operatorname{ch}_{\Norm\to\Rad}\;}
    \Rad_{n,\bullet,\bullet},\\
    \Rad_{n,\bullet,\bullet}
    \xleftarrow{\;\pi_{\Rad}\;}
    \Rad^{\mathrm{wd}}_{n,\bullet,\bullet}
    \xrightarrow{\;\operatorname{ch}_{\Rad\to\Norm}\;}
    \Norm_{n,\bullet,\bullet}
  \end{equations*}
  are well-defined maps of bisimplicial sets over $\ProfOp_{n,\bullet,\bullet}$, independent of the radial trivializations chosen in \lk{construction.15.1.27}{Construction\nobreakspace 15.1.27\null }.
  \item\ilb{item:cmod-width-resolution-values} On a simplex $(E,\varepsilon_*)$ of external degree $p$, both collar changes equal $E$ on $\{r\leq1-2\varepsilon_0\}$.
  On $\{r\geq1-\varepsilon_p\}$, $\operatorname{ch}_{\Norm\to\Rad}(E,\varepsilon_*)$ equals $\Col_r(\partial E)$ and $\operatorname{ch}_{\Rad\to\Norm}(E,\varepsilon_*)$ equals $\Col_1(\partial E)$.
\end{enumerate}
\end{lemma}
\begin{proof}[prf:cmod-width-resolution-bisimplicial]
\emph{Assertion~\lk{section*.1969}{\textup{{\textup  {(i)}}\null }}.}
For $n=0$, every $\varepsilon\in(0,1/16)$ is valid (\lk{convention.15.1.6}{Convention\nobreakspace 15.1.6\null }), so let $n\geq1$ and put $B=\partial E$.

If $E\in\Norm_{n,k,p}$ has collar width $a$, then $a$ is a common collar width of $B$ (\lk{lemma.13.8.8}{Lemma\nobreakspace 13.8.8\null }), and every $\varepsilon\in(0,1/16)$ with $8\varepsilon\leq a$ is valid by \lk{section*.1937}{Lemma\nobreakspace 15.1.25\null \nobreakspace\textup{{\textup  {(ii)}}\null }} for $r_0=1-4\varepsilon$.
If $E\in\Rad_{n,k,p}$ has radial collar radius $r_E$ and $a$ is a common collar width of $B$ (\lk{lemma.13.8.15}{Lemma\nobreakspace 13.8.15\null }), then every $\varepsilon\in(0,1/16)$ with $8\varepsilon\leq a$ and $1-4\varepsilon\geq r_E$ is valid by \lk{lemma.13.8.8}{Lemma\nobreakspace 13.8.8\null } and \lk{lemma.15.1.9}{Lemma\nobreakspace 15.1.9\null }.
Hence $E$ has a valid width.

Let $\varepsilon$ be valid for $E$, and let $0<\varepsilon'\leq\varepsilon$.
Then $8\varepsilon'$ is a common collar width of $B$ (\lk{lemma.13.8.8}{Lemma\nobreakspace 13.8.8\null }), and the collar identity for $E$ restricts to $\{r\geq1-4\varepsilon'\}$ (\lk{section*.1952}{Lemma\nobreakspace 15.1.31\null \nobreakspace\textup{{\textup  {(ii)}}\null }}, \lk{section*.1951}{Lemma\nobreakspace 15.1.31\null \nobreakspace\textup{{\textup  {(i)}}\null }}).
Hence $\varepsilon'$ is valid for $E$.

Put $\chi=\abs{\alpha}\times\abs{\sigma}$.
The family $\chi^*E$ is normal or normal radial, as $E$ is, and has boundary $\chi^*B$ (\lk{section*.1553}{Theorem\nobreakspace 13.9.1\null \nobreakspace\textup{{\textup  {(iv)}}\null }}, \lk{proposition.15.1.34}{Proposition\nobreakspace 15.1.34\null }).
Every common collar width of $B$ is one of $\chi^*B$ (\lk{section*.1537}{Lemma\nobreakspace 13.8.10\null \nobreakspace\textup{{\textup  {(i)}}\null }}), and the collar identity for $E$ pulls back to the one for $\chi^*E$ (\lk{section*.1953}{Lemma\nobreakspace 15.1.31\null \nobreakspace\textup{{\textup  {(iii)}}\null }}).
Hence every valid width for $E$ is valid for $\chi^*E$.

\emph{Assertions~\lk{section*.1970}{\textup{{\textup  {(ii)}}\null }} and~\lk{section*.1971}{\textup{{\textup  {(iii)}}\null }}.}
By~\lk{section*.1969}{\textup{{\textup  {(i)}}\null }}, every entry of a chain $\varepsilon_*$ over $E$ is valid for $E$ and for every base change of $E$.
Hence $\Norm^{\mathrm{wd}}_{n,\bullet,\bullet}$ and $\Rad^{\mathrm{wd}}_{n,\bullet,\bullet}$ are bisimplicial sets, and $\pi_{\Norm}$ and $\pi_{\Rad}$ are maps of bisimplicial sets over $\ProfOp_{n,\bullet,\bullet}$.

Let $(E,\varepsilon_*)\in(Y^{\mathrm{wd}}_{n,k})_p$, and put $(d,g)=(1,h_e)$ if $Y=\Norm$ and $(d,g)=(r,\check h_e)$ if $Y=\Rad$.
Since $0<\varepsilon_p\leq e\leq\varepsilon_0$, the radius function $g$ satisfies
\[
  g=d\quad\text{on }[1-4\varepsilon_0,1-2\varepsilon_0],
  \qquad
  g=1+r-d\quad\text{on }[1-\varepsilon_p,1].
\]
By \lk{section*.1965}{Lemma\nobreakspace 15.1.46\null \nobreakspace\textup{{\textup  {(i)}}\null }} and \lk{section*.1966}{Lemma\nobreakspace 15.1.46\null \nobreakspace\textup{{\textup  {(ii)}}\null }} with $\varepsilon=\varepsilon_0$ and $\delta=\varepsilon_p$, the partition $\overline\Theta_{g,d}(E)$ does not depend on the radial trivialization, has the values in~\lk{section*.1971}{\textup{{\textup  {(iii)}}\null }} (\lk{section*.1952}{Lemma\nobreakspace 15.1.31\null \nobreakspace\textup{{\textup  {(ii)}}\null }}), and has boundary $\partial E$.
It belongs to $\Rad_{n,k,p}$ if $Y=\Norm$ and to $\Norm_{n,k,p}$ if $Y=\Rad$.

For ordinal maps $\alpha\colon[\ell]\to[k]$ and $\sigma\colon[p']\to[p]$, put $\varepsilon'_j=\varepsilon_{\sigma(j)}$.
Then
\[
  e(\abs{\sigma}q')=\sum_{j=0}^{p'}q'_j\varepsilon'_j\leq\varepsilon'_0\leq\varepsilon_0.
\]
Hence $g(r,\abs{\sigma}q')$ is given by the formula of \lk{construction.15.1.45}{Construction\nobreakspace 15.1.45\null } for $\varepsilon'_*$, and it equals $d$ for $r\leq1-2\varepsilon'_0$.
By \lk{section*.1967}{Lemma\nobreakspace 15.1.46\null \nobreakspace\textup{{\textup  {(iii)}}\null }} with $\varepsilon'=\varepsilon'_0$, both collar changes commute with base change along $\abs{\alpha}\times\abs{\sigma}$.
\end{proof}

For a map of simplicial sets $X\to\ProfOp_{n,k}$ and a map $u$ of simplicial sets over $\ProfOp_{n,k}$, write $u^X=\id_X\times_{\ProfOp_{n,k}}u$ for its strict base change along $X\to\ProfOp_{n,k}$.

\needspace{7\baselineskip}
\begin{theorem}[Collar changes are equivalences over boundary profiles]
\label{thm:cmod-collar-comparison}
Let $k\geq0$, and let $X\to\ProfOp_{n,k}$ be a map of simplicial sets.
Then the base-changed maps of \lk{lemma.15.1.47}{Lemma\nobreakspace 15.1.47\null },
\begin{equations*}[c]
  X\times_{\ProfOp_{n,k}}\Norm_{n,k}
  \xleftarrow{\;\pi_{\Norm}^X\;}
  X\times_{\ProfOp_{n,k}}\Norm^{\mathrm{wd}}_{n,k}
  \xrightarrow{\;\operatorname{ch}_{\Norm\to\Rad}^X\;}
  X\times_{\ProfOp_{n,k}}\Rad_{n,k},\\
  X\times_{\ProfOp_{n,k}}\Rad_{n,k}
  \xleftarrow{\;\pi_{\Rad}^X\;}
  X\times_{\ProfOp_{n,k}}\Rad^{\mathrm{wd}}_{n,k}
  \xrightarrow{\;\operatorname{ch}_{\Rad\to\Norm}^X\;}
  X\times_{\ProfOp_{n,k}}\Norm_{n,k},
\end{equations*}
are weak equivalences of simplicial sets, and the induced equivalences $\abs{\operatorname{ch}_{\Norm\to\Rad}^X}\abs{\pi_{\Norm}^X}^{-1}$ and $\abs{\operatorname{ch}_{\Rad\to\Norm}^X}\abs{\pi_{\Rad}^X}^{-1}$ are mutually inverse in $\Spa$ over $\abs{X}$.
\end{theorem}
The equivalence compares radial and product collars in families over the same space of boundary profiles.

\begin{proof}[prf:cmod-collar-comparison]
Suppress the subscript $k$ on maps throughout the proof.

\emph{Step~1: $\pi_Y$ and $\pr$ are weak equivalences.}
Fix $Y\in\{\Norm,\Rad\}$ and the external degree $p$ in the bisimplicial set of \lk{construction.15.1.44}{Construction\nobreakspace 15.1.44\null }.
In the remaining simplicial direction, the fibre over each $E\in Y_{n,k,p}$ is the nerve of the poset of valid widths for $E$, ordered by $\geq$, which is nonempty and filtered (\lk{section*.1969}{Lemma\nobreakspace 15.1.47\null \nobreakspace\textup{{\textup  {(i)}}\null }}).
By \lk{proposition.A.1.5}{Proposition\nobreakspace A.1.5\null }, this nerve is weakly contractible, so for every $p$ the augmentation to the constant simplicial set $Y_{n,k,p}$ is a weak equivalence.
Taking diagonals gives the weak equivalence $\pi_Y\colon Y^{\mathrm{wd}}_{n,k}\xrightarrow{\simeq}Y_{n,k}$ (\lk{proposition.A.9.14}{Proposition\nobreakspace A.9.14\null }).

\emph{Step~2: the auxiliary resolution $\widehat Y^{\mathrm{wd}}_{n,k}$ and the lifts $\hat c_{\Norm\to\Rad}$, $\hat c_{\Rad\to\Norm}$.}
For $Y\in\{\Norm,\Rad\}$, let $\widehat Y^{\mathrm{wd}}_{n,k}$ be the diagonal of the bisimplicial set with $(p,s)$-simplices
\[
  (E,\varepsilon_*,\eta_0\geq\cdots\geq\eta_s),
  \qquad
  (E,\varepsilon_*)\in(Y^{\mathrm{wd}}_{n,k})_p,
  \qquad
  0<\eta_s\leq\eta_0\leq\varepsilon_p/8.
\]
An external ordinal pullback replaces $\varepsilon_p$ by a width at least $\varepsilon_p$, so it preserves the bound on $\eta_0$.
For fixed $(E,\varepsilon_*)$, the remaining simplicial direction is the nerve of the nonempty filtered interval $(0,\varepsilon_p/8]$, ordered by $\geq$.
Hence forgetting $\eta_*$ gives a weak equivalence $\pr\colon\widehat Y^{\mathrm{wd}}_{n,k}\xrightarrow{\simeq}Y^{\mathrm{wd}}_{n,k}$ by \lk{proposition.A.1.5}{Proposition\nobreakspace A.1.5\null } and \lk{proposition.A.9.14}{Proposition\nobreakspace A.9.14\null }.
Since $\eta_0\leq\varepsilon_0$, the width $\eta_0$ is valid for $E$ (\lk{section*.1969}{Lemma\nobreakspace 15.1.47\null \nobreakspace\textup{{\textup  {(i)}}\null }}), so $8\eta_0$ is a common collar width of $\partial E$.
Since $1-4\eta_0>1-\varepsilon_p$, \lk{section*.1971}{Lemma\nobreakspace 15.1.47\null \nobreakspace\textup{{\textup  {(iii)}}\null }} shows that $\eta_0$ is valid for $\operatorname{ch}_{\Norm\to\Rad}(E,\varepsilon_*)$ when $Y=\Norm$, and for $\operatorname{ch}_{\Rad\to\Norm}(E,\varepsilon_*)$ when $Y=\Rad$.
Therefore $\hat c_{\Norm\to\Rad}(E,\varepsilon_*,\eta_*)=(\operatorname{ch}_{\Norm\to\Rad}(E,\varepsilon_*),\eta_*)$ and $\hat c_{\Rad\to\Norm}(E,\varepsilon_*,\eta_*)=(\operatorname{ch}_{\Rad\to\Norm}(E,\varepsilon_*),\eta_*)$ define simplicial maps over $\ProfOp_{n,k}$ fitting into the commutative diagram (and its counterpart swapping $\Norm$ and $\Rad$)
\[
  \dg{158}{305.13861pt}{31.20155pt}{31.20155pt}
\]

\emph{Step~3: the homotopies $\pi_Y\pr\simeq\operatorname{ch}_{Y'\to Y}\hat c_{Y\to Y'}$.}
The involution $I(h)=1+r-h$ of real-valued PL functions interchanges $\max$ and $\min$, preserves radius functions, and satisfies $I(1)=r$, $I(1-u)=r+u$ for $u\in[0,1]$, and $I(h_e)=\check h_e$ (\lk{construction.15.1.45}{Construction\nobreakspace 15.1.45\null }).
Fix $Y\in\{\Norm,\Rad\}$, let $Y'$ be the other one, and put $(I_Y,d_Y)=(\id,1)$ if $Y=\Norm$ and $(I_Y,d_Y)=(I,r)$ if $Y=\Rad$.
For $(E,\varepsilon_*,\eta_*)\in(\widehat Y^{\mathrm{wd}}_{n,k})_p$, set $b(q)=\sum_{j=0}^p q_j\eta_j$, extend $\check h_b$ by $r$ on $[1-4\varepsilon_0,1-4\eta_0]$, and put $h_{\max}=\max\{h_e,\check h_b\}$.
Then $h_{\max}$ is a radius function on $[1-4\varepsilon_0,1]\times\Delta^p$ equal to $1$ on $[1-4\varepsilon_0,1-2\varepsilon_0]\cup[1-\eta_p,1]$, so $I_Y(h_{\max})$ is a radius function equal to $d_Y$ there; for $Y=\Rad$, it is $\min\{\check h_e,h_b\}$ with $h_b$ extended by $1$.
We claim that
\[
  \operatorname{ch}_{Y'\to Y}\bigl(\hat c_{Y\to Y'}(E,\varepsilon_*,\eta_*)\bigr)
  =\overline\Theta_{I_Y(h_{\max}),d_Y}(E).
\]
On $\{r<1-2\eta_0\}$, we have $\check h_b=r$ and $h_{\max}=h_e$, so both sides equal $\overline\Theta_{I_Y(h_e),d_Y}(E)=\operatorname{ch}_{Y\to Y'}(E,\varepsilon_*)$ (\lk{section*.1971}{Lemma\nobreakspace 15.1.47\null \nobreakspace\textup{{\textup  {(iii)}}\null }}, \lk{section*.1943}{Lemma\nobreakspace 15.1.28\null \nobreakspace\textup{{\textup  {(iv)}}\null }}).
On $\{r>1-4\eta_0\}$, we have $h_e=r$ because $4\eta_0<\varepsilon_p$, so $h_{\max}=\check h_b$, and both sides equal $\Col_{I_Y(\check h_b)}(\partial E)$ (\lk{section*.1965}{Lemma\nobreakspace 15.1.46\null \nobreakspace\textup{{\textup  {(i)}}\null }}, \lk{section*.1952}{Lemma\nobreakspace 15.1.31\null \nobreakspace\textup{{\textup  {(ii)}}\null }}, \lk{section*.1951}{Lemma\nobreakspace 15.1.31\null \nobreakspace\textup{{\textup  {(i)}}\null }}).
The claim follows by \lk{lemma.13.3.5}{Lemma\nobreakspace 13.3.5\null }.

For every ordinal map $\zeta\colon[p]\to[1]$, set $u_\zeta(q)=\sum_{j=0}^p\zeta(j)q_j$, and define
\[
  \mathcal H_Y\colon\widehat Y^{\mathrm{wd}}_{n,k}\times\Delta^1\longrightarrow Y_{n,k},
  \qquad
  \mathcal H_Y(E,\varepsilon_*,\eta_*;\zeta)=\overline\Theta_{I_Y(\max\{h_{\max},1-u_\zeta\}),d_Y}(E).
\]
The radius function $I_Y(\max\{h_{\max},1-u_\zeta\})$ equals $d_Y$ on $[1-4\varepsilon_0,1-2\varepsilon_0]\cup[1-\eta_p,1]$, so $\mathcal H_Y$ takes values in $Y_{n,k}$ and commutes with the projections to $\ProfOp_{n,k}$ (\lk{section*.1966}{Lemma\nobreakspace 15.1.46\null \nobreakspace\textup{{\textup  {(ii)}}\null }}).
Let $\sigma\colon[p']\to[p]$ be an ordinal map.
The functions $e$, $b$, and $u_\zeta$ for a simplex pull back along $\abs{\sigma}$ to those for its image under $\sigma^*$, and the pullback of $h_e$ equals $1$ for $r\leq1-2\varepsilon_{\sigma(0)}$.
Hence $\mathcal H_Y$ commutes with $\sigma^*$ by \lk{section*.1967}{Lemma\nobreakspace 15.1.46\null \nobreakspace\textup{{\textup  {(iii)}}\null }} with $\varepsilon'=\varepsilon_{\sigma(0)}$, so $\mathcal H_Y$ is a simplicial map over $\ProfOp_{n,k}$.
When $\zeta\equiv0$, we have $I_Y(\max\{h_{\max},1\})=I_Y(1)=d_Y$, so $\mathcal H_Y(-,0)=\overline\Theta_{d_Y,d_Y}(E)=\pi_Y\pr(E,\varepsilon_*,\eta_*)$.
When $\zeta\equiv1$, we have $I_Y(\max\{h_{\max},0\})=I_Y(h_{\max})$, so $\mathcal H_Y(-,1)=\operatorname{ch}_{Y'\to Y}\hat c_{Y\to Y'}(E,\varepsilon_*,\eta_*)$.
Thus $\mathcal H_Y$ is a simplicial homotopy $\pi_Y\pr\simeq\operatorname{ch}_{Y'\to Y}\hat c_{Y\to Y'}$ over $\ProfOp_{n,k}$.

\emph{Step~4: base change and realization.}
Because diagonals commute with pullbacks of bisimplicial sets, for each $Y\in\{\Norm,\Rad\}$ the maps $\pi_Y^X$ and $\pr^X$ are diagonals of bisimplicial projections whose fibres in every external degree $p$ are the same nerves of nonempty filtered posets as in Steps~1 and~2.
Hence $\pi_Y^X$ and $\pr^X$ are weak equivalences by \lk{proposition.A.1.5}{Proposition\nobreakspace A.1.5\null } and \lk{proposition.A.9.14}{Proposition\nobreakspace A.9.14\null }.
Pulling back the strict identities $\operatorname{ch}_{\Norm\to\Rad}\pr=\pi_{\Rad}\hat c_{\Norm\to\Rad}$ and $\operatorname{ch}_{\Rad\to\Norm}\pr=\pi_{\Norm}\hat c_{\Rad\to\Norm}$ and the simplicial homotopies $\mathcal H_{\Norm}$ and $\mathcal H_{\Rad}$ along $X\to\ProfOp_{n,k}$ gives, over $X$,
\begin{equations*}[rL1rL]
  \operatorname{ch}_{\Norm\to\Rad}^X\pr^X&=\pi_{\Rad}^X\hat c_{\Norm\to\Rad}^X, &
  \pi_{\Norm}^X\pr^X&\simeq\operatorname{ch}_{\Rad\to\Norm}^X\hat c_{\Norm\to\Rad}^X,\\
  \operatorname{ch}_{\Rad\to\Norm}^X\pr^X&=\pi_{\Norm}^X\hat c_{\Rad\to\Norm}^X, &
  \pi_{\Rad}^X\pr^X&\simeq\operatorname{ch}_{\Norm\to\Rad}^X\hat c_{\Rad\to\Norm}^X.
\end{equations*}
The natural homeomorphisms $\abs{A\times\Delta^1}\cong\abs{A}\times[0,1]$ for simplicial sets $A$ turn these simplicial homotopies into homotopies over $\abs{X}$, and the realizations of $\pi_Y^X$ and $\pr^X$ are invertible in $\Spa$ over $\abs{X}$ (\lk{proposition.A.9.9}{Proposition\nobreakspace A.9.9\null }).
We obtain over $\abs{X}$ the homotopies
\begin{equations*}[rL]
  \abs{\operatorname{ch}_{\Rad\to\Norm}^X}\abs{\pi_{\Rad}^X}^{-1}\abs{\operatorname{ch}_{\Norm\to\Rad}^X}\abs{\pi_{\Norm}^X}^{-1}
  &\simeq\abs{\operatorname{ch}_{\Rad\to\Norm}^X}\abs{\hat c_{\Norm\to\Rad}^X}\abs{\pr^X}^{-1}\abs{\pi_{\Norm}^X}^{-1}\\
  &\simeq\abs{\pi_{\Norm}^X}\abs{\pr^X}\abs{\pr^X}^{-1}\abs{\pi_{\Norm}^X}^{-1}\simeq\id,\\
  \abs{\operatorname{ch}_{\Norm\to\Rad}^X}\abs{\pi_{\Norm}^X}^{-1}\abs{\operatorname{ch}_{\Rad\to\Norm}^X}\abs{\pi_{\Rad}^X}^{-1}
  &\simeq\abs{\operatorname{ch}_{\Norm\to\Rad}^X}\abs{\hat c_{\Rad\to\Norm}^X}\abs{\pr^X}^{-1}\abs{\pi_{\Rad}^X}^{-1}\\
  &\simeq\abs{\pi_{\Rad}^X}\abs{\pr^X}\abs{\pr^X}^{-1}\abs{\pi_{\Rad}^X}^{-1}\simeq\id.
\end{equations*}
Hence $\abs{\operatorname{ch}_{\Norm\to\Rad}^X}\abs{\pi_{\Norm}^X}^{-1}$ and $\abs{\operatorname{ch}_{\Rad\to\Norm}^X}\abs{\pi_{\Rad}^X}^{-1}$ are mutually inverse equivalences in $\Spa$ over $\abs{X}$, and $\operatorname{ch}_{\Norm\to\Rad}^X$ and $\operatorname{ch}_{\Rad\to\Norm}^X$ are weak equivalences (\lk{proposition.A.9.9}{Proposition\nobreakspace A.9.9\null }).
\end{proof}

Setting $X=\ProfOp_{n,k}$ in \lk{theorem.15.1.48}{Theorem\nobreakspace 15.1.48\null } shows that $\pi_{\Norm,k}$, $\operatorname{ch}_{\Norm\to\Rad,k}$, $\pi_{\Rad,k}$, and $\operatorname{ch}_{\Rad\to\Norm,k}$ are weak equivalences inducing mutually inverse equivalences $\abs{\Norm_{n,k}}\simeq\abs{\Rad_{n,k}}$ over $\abs{\ProfOp_{n,k}}$ in $\Spa$.

\begin{corollary}[Collar changes match the cone families]
\label{cor:cmod-collar-comparison-atomic}
Let $n\geq1$.
The subset $\Cone^{\mathrm{wd}}_n\subseteq\Norm^{\mathrm{wd}}_{n,0}$ (\lk{construction.15.1.44}{Construction\nobreakspace 15.1.44\null }) equals $\operatorname{ch}_{\Norm\to\Rad,0}^{-1}(\Cone^{\mathrm{rad}}_n)$ and is a union of connected components of $\Norm^{\mathrm{wd}}_{n,0}$.
The maps $\pi_{\Norm}$ and $\operatorname{ch}_{\Norm\to\Rad}$ induce weak equivalences
\[
  \Cone^{\mathrm{nor}}_n
  \xleftarrow{\;\simeq\;}
  \Cone^{\mathrm{wd}}_n
  \xrightarrow{\;\simeq\;}
  \Cone^{\mathrm{rad}}_n
\]
and, for every $k\geq0$, with pullbacks formed along $e_0^*$, weak equivalences
\[
  \Cone^{\mathrm{nor}}_n\times_{\Norm_{n,0}}\Norm_{n,k}
  \xleftarrow{\;\simeq\;}
  \Cone^{\mathrm{wd}}_n\times_{\Norm^{\mathrm{wd}}_{n,0}}\Norm^{\mathrm{wd}}_{n,k}
  \xrightarrow{\;\simeq\;}
  \Cone^{\mathrm{rad}}_n\times_{\Rad_{n,0}}\Rad_{n,k}.
\]
\end{corollary}
\begin{proof}[prf:cmod-collar-comparison-atomic]
At $k=0$, $\overline\Theta_{h_e,1}$ restricts on each vertex fibre to a face-preserving stratified PL isomorphism $E|_{e_j}\xrightarrow{\cong}\operatorname{ch}_{\Norm\to\Rad}(E,\varepsilon_*)|_{e_j}$ (\lk{lemma.15.1.28}{Lemma\nobreakspace 15.1.28\null }).
A vertex of $\Norm_{n,0}$ is the normal model of its interior (\lk{theorem.13.8.11}{Theorem\nobreakspace 13.8.11\null }), so it lies in $\Cone^{\mathrm{nor}}_n$ if and only if it is a face-marked abstract cone (\lk{corollary.15.1.39}{Corollary\nobreakspace 15.1.39\null }).
Applying \lk{proposition.15.1.42}{Proposition\nobreakspace 15.1.42\null } to the vertex isomorphisms and their inverses gives $\Cone^{\mathrm{wd}}_n=\pi_{\Norm,0}^{-1}(\Cone^{\mathrm{nor}}_n)=\operatorname{ch}_{\Norm\to\Rad,0}^{-1}(\Cone^{\mathrm{rad}}_n)$.

The subset $\Cone^{\mathrm{nor}}_n\subseteq\Norm_{n,0}$ is a union of connected components by \lk{section*.1794}{Proposition\nobreakspace 14.7.21\null \nobreakspace\textup{{\textup  {(i)}}\null }}, and hence so is its preimage $\Cone^{\mathrm{wd}}_n\subseteq\Norm^{\mathrm{wd}}_{n,0}$.
By \lk{corollary.15.1.36}{Corollary\nobreakspace 15.1.36\null }, every two vertex fibres of a simplex of $\Rad_{n,0}$ are isomorphic by a face-preserving stratified PL isomorphism, so $\Cone^{\mathrm{rad}}_n\subseteq\Rad_{n,0}$ is a union of connected components by \lk{proposition.15.1.42}{Proposition\nobreakspace 15.1.42\null }.

The maps $\pi_{\Norm}$ and $\operatorname{ch}_{\Norm\to\Rad}$ commute with $e_0^*$ (\lk{section*.1970}{Lemma\nobreakspace 15.1.47\null \nobreakspace\textup{{\textup  {(ii)}}\null }}), so the middle pullback is the full preimage of each outer pullback, and the outer pullbacks are unions of connected components of $\Norm_{n,k}$ and $\Rad_{n,k}$.
Over every union of connected components of its target, a weak equivalence of simplicial sets restricts to a weak equivalence.
Hence the weak equivalences $\pi_{\Norm,k}$ and $\operatorname{ch}_{\Norm\to\Rad,k}$ of \lk{theorem.15.1.48}{Theorem\nobreakspace 15.1.48\null } restrict to all asserted weak equivalences.
\end{proof}

\needspace{6\baselineskip}
\section{Radial references and atomic normal radial families}\label{sec:cmod-annulus-cone}

Every atomic normal radial family $E$ is isomorphic, by a face-preserving stratified PL isomorphism fixing $\{\hat r=1\}$, to the radial reference $\RadRef_k(\pi_k^{\mathrm{rad}}(E))$ built from its boundary profile $\partial E$ and, when $k\geq1$, its tail $d_0E$ (\lk{theorem.15.2.33}{Theorem\nobreakspace 15.2.33\null }).
The next section upgrades this pointwise statement to the Cone Classification (\lk{theorem.15.3.18}{Theorem\nobreakspace 15.3.18\null }).

\begin{notation}[The outer boundary and outer faces]
\label{not:cmod-outer-boundary}
For $k\geq0$, define the \emph{gauge} $\hat r(x,T)=\max\{r,\tau\}$ on $D^n\times\Delta^k$ (\lk{convention.15.1.1}{Convention\nobreakspace 15.1.1\null }), and set
\[
  \Gamma=\{\hat r=1\}\subseteq D^n\times\Delta^k.
\]
When $k=0$, we have $\hat r=r$ and $\Gamma=\partial D^n$; when $k\geq1$, we have $\Gamma=(\partial D^n\times\Delta^k)\cup(D^n\times\{\tau=1\})$.
For $k\geq1$, the \emph{outer faces} of $\Gamma$ are $\mathring D^n_{J,\epsilon}\times\{\tau<1\}$ and $\mathring D^n_{J,\epsilon}\times\{\tau=1\}$ for $(J,\epsilon)\in\mathcal F_n$, where $\mathring D^n_{J,\epsilon}\subseteq\partial D^n$ is the signed open spatial face of \lk{notation.13.8.1}{Notation\nobreakspace 13.8.1\null }, together with $\mathring D^n\times\{\tau=1\}$.
\end{notation}

The next lemma applies to the two partitions of $\Gamma$ used below, the trace of a conical germ (\lk{construction.15.2.9}{Construction\nobreakspace 15.2.9\null }) and the outer boundary partition of a profile--tail pair (\lk{construction.15.2.22}{Construction\nobreakspace 15.2.22\null }).

\begin{lemma}[Traces on the outer boundary are triangulated partitions]
\label{lem:cmod-outer-partition-triangulated}
Let $k\geq1$, let $\Gamma$ and its outer faces be as in \lk{notation.15.2.1}{Notation\nobreakspace 15.2.1\null }, and let $\Gamma=\Gamma_1\cup\cdots\cup\Gamma_s$ be a cover by compact subpolyhedra, each a union of outer faces.
For every $1\leq i\leq s$, let $\mathcal Q_i$ be a triangulated partition (\lk{definition.11.2.5}{Definition\nobreakspace 11.2.5\null }) of a polyhedron containing $\Gamma_i$ as a compact subpolyhedron.
Let $X$ be a partition of $\Gamma$ whose pieces in every outer face $\Gamma'$ are, for some $i$ with $\Gamma'\subseteq\Gamma_i$, the rowwise connected components of the intersections of $\Gamma'$ with the pieces of $\mathcal Q_i$.
Then $X$ is a triangulated partition of $\Gamma$.
\end{lemma}
\begin{proof}[prf:cmod-outer-partition-triangulated]
Choose a triangulation of the polyhedron of each $\mathcal Q_i$ compatible with $\mathcal Q_i$.
The compact set $\Gamma_i$ meets only finitely many of its closed simplices, in compact subpolyhedra (\lk{lemma.11.1.5}{Lemma\nobreakspace 11.1.5\null }, \lk{section*.1240}{Lemma\nobreakspace 11.1.13\null \nobreakspace\textup{{\textup  {(i)}}\null }}).
By \lk{proposition.A.11.8}{Proposition\nobreakspace A.11.8\null }, $\Gamma$ has a finite triangulation in which the following compact subpolyhedra are subcomplexes: each $\Gamma_i$, its intersections with these closed simplices, and the intersections of $\Gamma$ with $\{x_j=1\}$, $\{x_j=-1\}$, $\{\tau=1\}$, and $\{T_l=0\}$ for $1\leq j\leq n$ and $1\leq l\leq k$.

Let $O$ be an open simplex of this triangulation.
Each of these subcomplexes contains $O$ or is disjoint from it.
Hence $O$ lies in a single outer face $\Gamma'$ and in a single row (\lk{lemma.13.4.2}{Lemma\nobreakspace 13.4.2\null }).
Let $i$ be the index chosen for $\Gamma'$.
Then $O$ lies in the interior of the smallest closed simplex of the triangulation of $\mathcal Q_i$ that contains it, and therefore in a single piece of $\mathcal Q_i$.
Since $O$ is connected, it lies in a single piece of $X$.
Hence the triangulation of $\Gamma$ is compatible with $X$, whose pieces are connected by definition.
\end{proof}

\begin{construction}[Angular coarsening on the outer boundary]
\label{con:cmod-outer-angular}
Let $k\geq1$, let $\Gamma$ and its outer faces be as in \lk{notation.15.2.1}{Notation\nobreakspace 15.2.1\null }, and let $X$ be a triangulated partition of $\Gamma$ (\lk{definition.11.2.5}{Definition\nobreakspace 11.2.5\null }) refining the outer faces and rows.
Write $\Gamma_S$ for the unique outer face containing a piece $S\in X$, and $\dim$ for the dimension of a piece (\lk{definition.11.5.2}{Definition\nobreakspace 11.5.2\null }) and of a convex set.
On each row $\Row_m^k$ ($0\leq m\leq k$), let $\sim$ be the equivalence relation on the pieces of $X$ over $\Row_m^k$ generated by setting $S\sim S'$ whenever $S\cap\overline{S'}\neq\varnothing$, $\Gamma_S\neq\Gamma_{S'}$, and
\[
  \dim S-\dim\bigl(\Gamma_S\cap(D^n\times\Row_m^k)\bigr)
  =\dim S'-\dim\bigl(\Gamma_{S'}\cap(D^n\times\Row_m^k)\bigr).
\]
The \emph{angular coarsening} $\Ang_\Gamma(X)$ is the partition of $\Gamma$ consisting, on each row $\Row_m^k$, of the connected components of the sets $\bigcup_{S'\sim S}S'$.
\end{construction}

\begin{construction}[Outer cones]
\label{con:cmod-outer-cone}
In the setting of \lk{construction.15.2.3}{Construction\nobreakspace 15.2.3\null }, the \emph{outer cone} $\Cone_\Gamma(X)$ is the partition of $\mathring D^n\times\DSt{k}$ consisting of the piece $\{(0,0)\}$ and, for each $Y\in\Ang_\Gamma(X)$, the piece
\[
  \{\mu\omega:\omega\in Y,\ 0<\mu<1\}\cup\bigl(Y\cap(\mathring D^n\times\{\tau=1\})\bigr).
\]
\end{construction}

\begin{notation}[Gauges centred at an interior point]
\label{not:cmod-gauge-straightening}
For $k\geq1$ and $o\in\mathring D^n$, define on $D^n\times\Delta^k$ the \emph{gauge} $\rho_o$ centred at $o$, the \emph{combined gauge} $\hat\rho_o$, and the \emph{gauge straightening} $\operatorname{st}_o$ by
\begin{equations*}[c]
  \rho_o(y)=\max_{1\leq i\leq n}\max\left\{\frac{y_i-o_i}{1-o_i},\;\frac{o_i-y_i}{1+o_i}\right\},
  \qquad
  \hat\rho_o(y,T)=\max\{\rho_o(y),\tau\},\\
  \operatorname{st}_o(y,T)=\bigl(y-(1-\hat\rho_o(y,T))\,o,\;T\bigr).
\end{equations*}
For $n=0$, set $\rho_0(0)=0$.
\end{notation}

\begin{lemma}[Gauge straightening is a PL automorphism fixing $\Gamma$]
\label{lem:cmod-gauge-straightening}
Let $k\geq1$, let $o\in\mathring D^n$, put $c=(o,0)$, and keep \lk{notation.15.2.1}{Notation\nobreakspace 15.2.1\null } and \lk{notation.15.2.5}{Notation\nobreakspace 15.2.5\null }.
Then $\operatorname{st}_o$ is a PL automorphism of $D^n\times\Delta^k$ over $\Delta^k$ with inverse
\[
  \operatorname{st}_o^{-1}(y',T)=\bigl(y'+(1-\hat r(y',T))\,o,\;T\bigr).
\]
It satisfies $\operatorname{st}_o|_\Gamma=\id_\Gamma$, $\operatorname{st}_o(c)=(0,0)$, and $\operatorname{st}_o(c+\mu(\omega-c))=\mu\omega$ for every $\omega\in\Gamma$ and every $\mu\in[0,1]$.
\end{lemma}
\begin{proof}[prf:cmod-gauge-straightening]
On $D^n$, $\rho_o$ is PL, nonnegative, positively homogeneous of degree~$1$ about $o$, vanishes only at $o$, and satisfies $\rho_o(y)\leq1$ with $\rho_o(y)=1\iff y\in\partial D^n\iff\norm{y}_\infty=1$.
Hence $\hat\rho_o=\hat r=1$ on $\Gamma$, so $\operatorname{st}_o$ and the stated map $\operatorname{st}_o^{-1}$ fix $\Gamma$ pointwise and satisfy $\operatorname{st}_o(c)=(0,0)$ and $\operatorname{st}_o^{-1}(0,0)=c$.
For $v\in D^n\times\Delta^k$ and $0<s\leq1$, we have $\hat\rho_o(v)\leq s$ if and only if $c+(v-c)/s\in D^n\times\Delta^k$.
Hence every $v\in(D^n\times\Delta^k)\setminus\{c\}$ writes uniquely as $v=c+\mu(\omega-c)$ with $\mu=\hat\rho_o(v)\in(0,1]$ and $\omega\in\Gamma$.
Then $\operatorname{st}_o(v)=\mu\omega$ and $\hat r(\operatorname{st}_o(v))=\mu=\hat\rho_o(v)$, so $\operatorname{st}_o^{-1}(\operatorname{st}_o(v))=v$.
Conversely, by the case $o=0$, every $v'\in(D^n\times\Delta^k)\setminus\{(0,0)\}$ writes uniquely as $v'=\mu'\omega'$ with $\mu'=\hat r(v')\in(0,1]$ and $\omega'\in\Gamma$; then $\operatorname{st}_o^{-1}(v')=c+\mu'(\omega'-c)$, whence $\hat\rho_o(\operatorname{st}_o^{-1}(v'))=\mu'=\hat r(v')$ and $\operatorname{st}_o(\operatorname{st}_o^{-1}(v'))=\mu'\omega'=v'$.
Hence $\operatorname{st}_o$ and $\operatorname{st}_o^{-1}$ are mutually inverse PL automorphisms of $D^n\times\Delta^k$ over $\Delta^k$ (\lk{proposition.A.11.2}{Proposition\nobreakspace A.11.2\null }).
\end{proof}

\begin{hypothesis}[Conical coordinate-flag row germs]
\label{hyp:cmod-conical-germ}
Let $k\geq1$, fix $o\in\mathring D^n$, put $c=(o,0)$, and equip $\DCone^{\mathrm{cum}}_k$ with its row stratification (\lk{notation.13.2.21}{Notation\nobreakspace 13.2.21\null }).
Let $\widetilde{\mathcal P}$ be a coordinate-flag row germ on an open neighbourhood of $D^n\times\Delta^k$ in $\R^n\times\DCone^{\mathrm{cum}}_k$ (\lk{definition.13.4.5}{Definition\nobreakspace 13.4.5\null }) such that:
\begin{enumerate}[label=\textup{(\arabic*)}]
  \item $\{c\}$ is a stratum of $\widetilde{\mathcal P}$;
  \item for every $\mu\in(0,1]$ and every stratum $S$ of $\widetilde{\mathcal P}$, $c+\mu(S-c)\subseteq S$;
  \item at every $\omega=(y,T)\in\Gamma$ (\lk{notation.15.2.1}{Notation\nobreakspace 15.2.1\null }) with $J=\{j\in\{1,\ldots,n\}:\abs{y_j}=1\}\neq\varnothing$, the stratum of $\widetilde{\mathcal P}$ through $\omega$ satisfies the normal dimension bound at $J$ (\lk{definition.15.1.23}{Definition\nobreakspace 15.1.23\null }).
\end{enumerate}
\end{hypothesis}

\begin{notation}[Traces on the outer boundary]
\label{not:cmod-outer-boundary-trace}
Let $k\geq1$.
The \emph{outer-boundary trace} $\partial_\Gamma\mathcal P$ of a partition $\mathcal P$ of $D^n\times\DSt{k}$ is the partition of $\Gamma$ into the rowwise connected components of the intersections of the pieces of $\mathcal P$ with the outer faces (\lk{notation.15.2.1}{Notation\nobreakspace 15.2.1\null }).
\end{notation}

The outer faces separate $\{\tau<1\}$ from $\{\tau=1\}$ on $\partial D^n\times\Delta^k$, so $\partial_\Gamma\mathcal P$ can be finer than the restriction $\mathcal P|_\Gamma$.

\begin{construction}[The cube trace of a conical germ]
\label{con:cmod-germ-traces}
Under \lk{hypothesis.15.2.7}{Hypothesis\nobreakspace 15.2.7\null }, the \emph{cube trace} $\mathcal P$ of $\widetilde{\mathcal P}$ is the partition of $D^n\times\DSt{k}$ into the rowwise connected components of the intersections of the strata of $\widetilde{\mathcal P}$ with the open faces of $D^n$.
\end{construction}

\begin{lemma}[Gauge straightening carries a conical germ onto the outer cone of its trace]
\label{lem:cmod-outer-cones}
Under \lk{hypothesis.15.2.7}{Hypothesis\nobreakspace 15.2.7\null }, let $\mathcal P$ be the cube trace of $\widetilde{\mathcal P}$ (\lk{construction.15.2.9}{Construction\nobreakspace 15.2.9\null }).
Then $\partial_\Gamma\mathcal P$ (\lk{notation.15.2.8}{Notation\nobreakspace 15.2.8\null }) is a triangulated partition of $\Gamma$, and $\operatorname{st}_o$ carries $\mathcal P|_{\mathring D^n\times\Delta^k}$ onto $\Cone_\Gamma(\partial_\Gamma\mathcal P)$ (\lk{construction.15.2.4}{Construction\nobreakspace 15.2.4\null }).
\end{lemma}
\begin{proof}[prf:cmod-outer-cones]
Each outer face lies in the product of a single open face of $D^n$ with $\Delta^k$.
Hence the pieces of $\partial_\Gamma\mathcal P$ are the rowwise connected components of the intersections of the strata of $\widetilde{\mathcal P}$ with the outer faces (\lk{section*.1381}{Lemma\nobreakspace 13.3.3\null \nobreakspace\textup{{\textup  {(i)}}\null }}).
Since $\widetilde{\mathcal P}\in\PLStrat$ is a triangulated partition (\lk{definition.13.4.5}{Definition\nobreakspace 13.4.5\null }, \lk{lemma.11.5.3}{Lemma\nobreakspace 11.5.3\null }), so is $\partial_\Gamma\mathcal P$ (\lk{lemma.15.2.2}{Lemma\nobreakspace 15.2.2\null }).

\emph{Step~1: interior pieces are cones over the components of the sets $\widetilde P\cap\Gamma$.}
By \lk{lemma.15.2.6}{Lemma\nobreakspace 15.2.6\null }, every $v\in(D^n\times\Delta^k)\setminus\{c\}$ has a unique expression
\[
  v=c+\mu\bigl(\omega(v)-c\bigr),
  \qquad
  \mu=\hat\rho_o(v)\in(0,1],
  \quad
  \omega(v)\in\Gamma.
\]
The point $\omega(v)$ lies in the same row as $v$ and depends continuously on $v$.
Moreover, $v\in\mathring D^n\times\Delta^k$ if and only if $\mu<1$ or $\omega(v)\in\mathring D^n\times\{\tau=1\}$.

Let $\widetilde P\neq\{c\}$ be a stratum of $\widetilde{\mathcal P}$.
By hypothesis~\textup{(2)} of \lk{hypothesis.15.2.7}{Hypothesis\nobreakspace 15.2.7\null }, $v$ and $\omega(v)$ lie in the same stratum, so $\widetilde P\cap(\mathring D^n\times\Delta^k)$ is the union of the sets
\[
  P_Y=\bigl\{c+\mu(\omega-c):\omega\in Y,\ 0<\mu<1\bigr\}\cup\bigl(Y\cap(\mathring D^n\times\{\tau=1\})\bigr)
\]
over the connected components $Y$ of $\widetilde P\cap\Gamma$.
Each $P_Y$ is connected, because it consists of the image of $Y\times(0,1)$ and limit points of that image.
Distinct $P_Y$ lie in distinct components of $\widetilde P\cap(\mathring D^n\times\Delta^k)$, because $v\mapsto\omega(v)$ is continuous.
Since $\mathring D^n$ is a single open face of $D^n$, the sets $P_Y$ for all $\widetilde P\neq\{c\}$ are the pieces of $\mathcal P|_{\mathring D^n\times\Delta^k}$ other than $\{c\}$.
By \lk{lemma.15.2.6}{Lemma\nobreakspace 15.2.6\null }, $\operatorname{st}_o$ maps $c$ to $(0,0)$ and $P_Y$ onto
\[
  \{\mu\omega:\omega\in Y,\ 0<\mu<1\}\cup\bigl(Y\cap(\mathring D^n\times\{\tau=1\})\bigr).
\]
It remains to show that the pieces of $\Ang_\Gamma(\partial_\Gamma\mathcal P)$ are the connected components of the sets $\widetilde P\cap\Gamma$.

\emph{Step~2: angular classes are unions of components of the sets $\widetilde P\cap\Gamma$.}
Let $\widetilde P$ be a stratum of $\widetilde{\mathcal P}$ over the row $R_m=(\DCone^{\mathrm{cum}}_k)_m$, let $d=\dim\widetilde P-m$ be its relative spatial dimension, let $\omega=(y,T)\in\widetilde P\cap\Gamma$, and put $J=\{j:\abs{y_j}=1\}$.
By hypothesis~\textup{(3)} of \lk{hypothesis.15.2.7}{Hypothesis\nobreakspace 15.2.7\null }, $J\subseteq\{n-d+1,\ldots,n\}$.
By \lk{definition.13.4.5}{Definition\nobreakspace 13.4.5\null }, $(\last_d x,T)$ maps a neighbourhood $N$ of $\omega$ in $\widetilde P$ by a PL homeomorphism onto a product $U_d\times U_B$ of an open box in $\R^d$ and a convex relatively open subset of $R_m$.
We choose $N$ so small that $\abs{x_i}<1$ for $i\notin J$ and $y_jx_j>0$ for $j\in J$ on $N$, and $\tau<1$ on $N$ if $T_1<1$.

Every $j\in J$ is a coordinate of $U_d$.
Hence the outer faces cut $N\cap\Gamma$ into the sets
\begin{equations*}[l'l]
  \bigl\{x_{J'}=y_{J'},\ \abs{x_{J\setminus J'}}<1,\ \tau<1\bigr\} & (\varnothing\neq J'\subseteq J),\\
  \bigl\{x_{J'}=y_{J'},\ \abs{x_{J\setminus J'}}<1,\ \tau=1\bigr\} & (J'\subseteq J,\text{ when }T_1=1).
\end{equations*}
Each of these sets is convex in the coordinates $(\last_d x,T)$ and contains $\omega$ in its closure, because $\mu T\in R_m\cap\{\tau<1\}$ for $0<\mu<1$.
For $m\geq1$, deleting $T_1$ identifies $R_m\cap\{\tau=1\}$ with $\Row_{m-1}^{k-1}$, which has dimension $m-1$ (\lk{lemma.11.4.7}{Lemma\nobreakspace 11.4.7\null }).
With $e=0$ for the sets in $\{\tau<1\}$ and $e=1$ for those in $\{\tau=1\}$, the dimension of each set minus the dimension of its outer face over row~$m$ is therefore
\[
  \bigl(d-\abs{J'}+m-e\bigr)-\bigl(n-\abs{J'}+m-e\bigr)=d-n.
\]
Hence every piece of $\partial_\Gamma\mathcal P$ in $\widetilde P$ has the same difference $d-n$, and all pieces that meet $N$ are equivalent to the piece containing $\omega$ under the relation of \lk{construction.15.2.3}{Construction\nobreakspace 15.2.3\null }.

Conversely, let $S\subseteq\widetilde P$ and $S'\subseteq\widetilde P'$ be pieces over row~$m$ with equal differences and $S\cap\overline{S'}\neq\varnothing$.
Then $\widetilde P\cap\overline{\widetilde P'}\neq\varnothing$ and $\dim\widetilde P=\dim\widetilde P'$, so $\widetilde P=\widetilde P'$ (\lk{section*.1297}{Proposition\nobreakspace 11.2.31\null \nobreakspace\textup{{\textup  {(ii)}}\null }}).
Hence the union of each equivalence class is contained in a single set $\widetilde P\cap\Gamma$ and open in it.
The unions of the classes in $\widetilde P\cap\Gamma$ partition this set, so they are also closed in it, and their connected components are those of $\widetilde P\cap\Gamma$.
\end{proof}

\begin{notation}[The profile--tail base and projection]
\label{not:cmod-profile-tail}
Set $\ProfTail_{n,0}=\ProfOp_{n,0}$, and for $k\geq1$ set
\[
  \ProfTail_{n,k}=\ProfOp_{n,k}\times_{\ProfOp_{n,k-1}}\Rad_{n,k-1},
\]
the pullback along $d_0\colon\ProfOp_{n,k}\to\ProfOp_{n,k-1}$ and $\partial\colon\Rad_{n,k-1}\to\ProfOp_{n,k-1}$ (\lk{definition.13.8.14}{Definition\nobreakspace 13.8.14\null }, \lk{proposition.15.1.34}{Proposition\nobreakspace 15.1.34\null }).
Define the \emph{profile--tail projection} $\pi_k^{\mathrm{rad}}\colon\Rad_{n,k}\to\ProfTail_{n,k}$ by $\pi_0^{\mathrm{rad}}(E)=\partial E$ and $\pi_k^{\mathrm{rad}}(E)=(\partial E,d_0E)$ for $k\geq1$.
\end{notation}

\begin{notation}[Atomic normal and normal radial families]
\label{not:cmod-cone-sources}
For $k\geq0$, write, with pullbacks along $e_0^*$ (\lk{definition.15.1.35}{Definition\nobreakspace 15.1.35\null }, \lk{definition.14.7.3}{Definition\nobreakspace 14.7.3\null }),
\[
  (\Rad_{n,k})_{\mathrm{atom}}=\Cone^{\mathrm{rad}}_n\times_{\Rad_{n,0}}\Rad_{n,k},
  \qquad
  (\Norm_{n,k})_{\mathrm{atom}}=\Cone^{\mathrm{nor}}_n\times_{\Norm_{n,0}}\Norm_{n,k}\quad(n\geq1).
\]
Call an element $E\in((\Rad_{n,k})_{\mathrm{atom}})_p$ an \emph{atomic normal radial family} of degree $k$ over $\Delta^p$.
Write $\pi_k^{\mathrm{rad}}\colon(\Rad_{n,k})_{\mathrm{atom}}\to\ProfTail_{n,k}$ for the restriction of the profile--tail projection of \lk{notation.15.2.11}{Notation\nobreakspace 15.2.11\null }.
\end{notation}

\begin{definition}[$\Gamma$-relative and boundary-relative isomorphisms]
\label{def:cmod-relative-isomorphism}
Let $k,p\geq0$, let $E$ and $E'$ be partitions of $D^n\times\DSt{k}\times\Delta^p$, and let $\Gamma\subseteq D^n\times\Delta^k$ be the outer boundary of \lk{notation.15.2.1}{Notation\nobreakspace 15.2.1\null }.
A \emph{$\Gamma$-relative isomorphism} $E\to E'$ is a piecewise isomorphism (\lk{definition.11.2.1}{Definition\nobreakspace 11.2.1\null }) over $\DSt{k}\times\Delta^p$ mapping every closed face of $D^n$ onto itself and equal to $\id$ on $\Gamma\times\Delta^p$.
A \emph{boundary-relative isomorphism} $E\to E'$ is a piecewise isomorphism over $\DSt{k}\times\Delta^p$ mapping every closed face of $D^n$ onto itself and equal to $\id$ on $\partial D^n\times\Delta^k\times\Delta^p$.
\end{definition}

When $k=0$, we have $\Gamma=\partial D^n$, so $\Gamma$-relative and boundary-relative isomorphisms coincide.

\begin{lemma}[Collar pieces are open in unique strata]
\label{lem:cmod-collar-pieces}
Let $k,p\geq0$, let $E\in\Rad_{n,k,p}$ have boundary $B=\partial E$ and radial collar radius $\rho\in(0,1)$ (\lk{definition.15.1.8}{Definition\nobreakspace 15.1.8\null }), and let $\Theta_r$ be the radial trivialization of \lk{construction.15.1.27}{Construction\nobreakspace 15.1.27\null }.
Every piece $C$ of $\Col_r(B)|_{\{\rho<r<1\}}$ has the form $C=\Theta_r^{-1}(L\times(\rho,1))$ for a unique stratum $L$ of $\Ang(B)$, is connected, lies as an open subset in a unique stratum $S_E(L)$ of $E^\circ$, and satisfies $\dim S_E(L)=\dim C=\dim L+1$.
Moreover, $S_E(L)$ does not depend on the choice of radial collar radius $\rho$ of $E$.
\end{lemma}
\begin{proof}[prf:cmod-collar-pieces]
Because $E=\Col_r(B)$ on $\{r\geq\rho\}$, transitivity of restriction (\lk{section*.1381}{Lemma\nobreakspace 13.3.3\null \nobreakspace\textup{{\textup  {(i)}}\null }}) gives $E|_{\{\rho<r<1\}}=\Col_r(B)|_{\{\rho<r<1\}}$.
By \lk{section*.1945}{Lemma\nobreakspace 15.1.28\null \nobreakspace\textup{{\textup  {(vi)}}\null }}, $\Theta_r$ commutes with $r$ and maps $\Col_r(B)|_{\{0<r<1\}}$ onto $\Ang(B)\times(0,1)$.
Each stratum $L$ of $\Ang(B)$ is a connected PL manifold with boundary of pure dimension $\dim L$ (\lk{section*.1620}{Lemma\nobreakspace 13.12.2\null \nobreakspace\textup{{\textup  {(i)}}\null }}, \lk{section*.1296}{Proposition\nobreakspace 11.2.31\null \nobreakspace\textup{{\textup  {(i)}}\null }}), so $L\times(\rho,1)$ is connected of dimension $\dim L+1$.
Hence every piece $C$ of $\Col_r(B)|_{\{\rho<r<1\}}$ has the form $C=\Theta_r^{-1}(L\times(\rho,1))$ for a unique $L\in\Ang(B)$, is connected, and has dimension $\dim L+1$.
Since $E|_{\{\rho<r<1\}}=\Col_r(B)|_{\{\rho<r<1\}}$, $C$ lies in a unique stratum $S=S_E(L)$ of $E^\circ$ and is a connected component of the open subset $S\cap\{\rho<r<1\}$ of $S$.
Because $S$ is a connected PL manifold with boundary of pure dimension $\dim S$ (\lk{section*.1296}{Proposition\nobreakspace 11.2.31\null \nobreakspace\textup{{\textup  {(i)}}\null }}), it is locally connected, so $C$ is open in $S$ and $\dim S=\dim C=\dim L+1$.
For every second radial collar radius $\rho'$ of $E$, setting $\rho''=\max\{\rho,\rho'\}$ (\lk{lemma.15.1.9}{Lemma\nobreakspace 15.1.9\null }) gives $\Theta_r^{-1}(L\times(\rho'',1))\subseteq\Theta_r^{-1}(L\times(\rho,1))\cap\Theta_r^{-1}(L\times(\rho',1))$, so both define the same stratum $S_E(L)$.
\end{proof}

In the setting of \lk{lemma.15.2.14}{Lemma\nobreakspace 15.2.14\null }, we write $S_E(L)$ for the unique stratum of $E^\circ$ containing $\Theta_r^{-1}(L\times(\rho,1))$.

\begin{lemma}[Face-preserving isomorphisms match collar continuations]
\label{lem:cmod-collar-matching}
Let $k,p\geq0$, let $E,E'\in\Rad_{n,k,p}$ have boundaries $B=\partial E$ and $B'=\partial E'$, and let $H\colon E\xrightarrow{\cong}E'$ be a face-preserving stratified PL isomorphism over $\DSt{k}\times\Delta^p$.
Put $b=H|_{\partial D^n\times\Delta^k\times\Delta^p}$.
Then $b(\Ang(B))=\Ang(B')$, and for every $L\in\Ang(B)$,
\[
  H\bigl(S_E(L)\bigr)=S_{E'}\bigl(b(L)\bigr)
\]
(\lk{lemma.15.2.14}{Lemma\nobreakspace 15.2.14\null }).
In particular, if $B=B'$ and $H$ is a boundary-relative isomorphism (\lk{definition.15.2.13}{Definition\nobreakspace 15.2.13\null }), then $H(S_E(L))=S_{E'}(L)$ for every $L\in\Ang(B)$.
\end{lemma}
\begin{proof}[prf:cmod-collar-matching]
For $n=0$, $\Ang(B)=\Ang(B')=\varnothing$ (\lk{convention.15.1.6}{Convention\nobreakspace 15.1.6\null }), so let $n\geq1$.
Since $H$ is a face-preserving stratified PL isomorphism over $\DSt{k}\times\Delta^p$, its restriction $b\colon\partial_{\mathrm{mk}}(B)\xrightarrow{\cong}\partial_{\mathrm{mk}}(B')$ preserves every signed open face $\mathring D^n_{J,\epsilon}$ of $\partial D^n$ (\lk{notation.13.8.1}{Notation\nobreakspace 13.8.1\null }), every row $\Row_m^k\times\Delta^p$, closures, and piece dimensions.
By \lk{proposition.13.12.3}{Proposition\nobreakspace 13.12.3\null }, $b(\Ang(B))=\Ang(B')$.

Choose a common radial collar radius $\rho\in(0,1)$ of $E$ and $E'$ (\lk{lemma.15.1.9}{Lemma\nobreakspace 15.1.9\null }), and let $\Theta_r$ and $\Theta'_r$ be radial trivializations of $\Col_r(B)$ and $\Col_r(B')$ (\lk{construction.15.1.27}{Construction\nobreakspace 15.1.27\null }).
Fix $L\in\Ang(B)$, choose $y=(y_x,T_y,q_y)\in L$, and choose a sequence $(s_j)_{j\geq1}$ in $(\rho,1)$ with $s_j\to1$.
For each $j\geq1$, the point $c_j=\Theta_r^{-1}(y_x,s_j,T_y,q_y)$ lies in $\Theta_r^{-1}(L\times(\rho,1))\subseteq S_E(L)$.
As $j\to\infty$, $c_j\to\Theta_r^{-1}(y_x,1,T_y,q_y)=y$ by \lk{lemma.15.1.28}{Lemma\nobreakspace 15.1.28\null }\lk{section*.1941}{\textup{{\textup  {(ii)}}\null }}, \lk{section*.1945}{\textup{{\textup  {(vi)}}\null }}, so $H(c_j)\to H(y)=b(y)\in b(L)$.
Because $H$ is a bijection preserving $\partial D^n\times\Delta^k\times\Delta^p$, each $H(c_j)$ satisfies $r(H(c_j))<1$.
Because $r(H(c_j))\to r(b(y))=1$, for all sufficiently large $j$ we have $r(H(c_j))\in(\rho,1)$, so $H(c_j)$ lies in a piece of $\Col_r(B')|_{\{\rho<r<1\}}$.
Since $\Ang(B')\in\PLStrat$ on the compact space $\partial D^n\times\Delta^k\times\Delta^p$ is locally finite (\lk{section*.1620}{Lemma\nobreakspace 13.12.2\null \nobreakspace\textup{{\textup  {(i)}}\null }}, \lk{section*.1297}{Proposition\nobreakspace 11.2.31\null \nobreakspace\textup{{\textup  {(ii)}}\null }}), $\Ang(B')$ has finitely many strata.
Passing to a subsequence, there exists a single stratum $L'\in\Ang(B')$ such that $H(c_j)\in C'=(\Theta'_r)^{-1}(L'\times(\rho,1))$ for every $j\geq1$.
Write $\Theta'_r(H(c_j))=(w_j,r_j,T_j,q_j)$ with $(w_j,T_j,q_j)\in L'$.
Since $\Theta'_r(H(c_j))\to\Theta'_r(b(y))=(b_{\mathrm{sp}}(y),1,T_y,q_y)$, we have $(w_j,T_j,q_j)\to b(y)$, so $b(y)\in b(L)\cap\overline{L'}$.
Because $H(c_j)\in C'\cap H(S_E(L))$ and $C'\subseteq S_{E'}(L')$, the strata $S_{E'}(L')$ and $H(S_E(L))$ of $E'$ intersect and are therefore equal.
Since $H$ and $b$ are stratified PL isomorphisms, \lk{lemma.15.2.14}{Lemma\nobreakspace 15.2.14\null } gives
\[
  \dim L'+1=\dim S_{E'}(L')=\dim H\bigl(S_E(L)\bigr)=\dim S_E(L)=\dim L+1=\dim b(L)+1,
\]
hence $\dim L'=\dim b(L)$.
Since $b(y)\in b(L)\cap\overline{L'}$ in $\Ang(B')\in\PLStrat$, the frontier dimension inequality (\lk{section*.1297}{Proposition\nobreakspace 11.2.31\null \nobreakspace\textup{{\textup  {(ii)}}\null }}) forces $L'=b(L)$.
Therefore $H(S_E(L))=S_{E'}(b(L))$.
\end{proof}

\begin{construction}[Radial references]
\label{con:cmod-radial-partitions}
Let $p\geq0$.
For $k=0$ and $B\in(\ProfTail_{n,0})_p=\ProfOp_{n,0,p}$, put $\RadRef_0(B)=\operatorname{RAtom}(B)$ (\lk{construction.15.1.10}{Construction\nobreakspace 15.1.10\null }).
For $k\geq1$ and $(B,M)\in(\ProfTail_{n,k})_p$ (\lk{notation.15.2.11}{Notation\nobreakspace 15.2.11\null }), choose $\lambda\in(r_M,1)$ above a radial collar radius $r_M$ of $M$.
On $D^n\times\DSt{k}\times\Delta^p$, consider the open sets $U_1=\{r<\tau\}$ and $U_2=\{\lambda\tau<r<1,\ r>0\}$ covering $\{r<1\}\setminus(\{0\}\times\{0\}\times\Delta^p)=\{\max\{r,\tau\}>0,\ r<1\}$:
\begin{enumerate}[label=\textup{(\arabic*)}]
  \item\ilb{item:cmod-radial-partitions-interior-piece-partition} on $U_1=\{r<\tau\}$, let $\mathcal P_1$ consist of the rowwise connected components of the preimages of the strata of $M$ under $(x,T,q)\mapsto(x/\tau,\,T_{\geq2}/\tau,\,\samp_\tau(q))$ (\lk{notation.11.1.32}{Notation\nobreakspace 11.1.32\null });
  \item\ilb{item:cmod-radial-partitions-collar-piece-partition} on $U_2=\{\lambda\tau<r<1,\ r>0\}$, let $\mathcal P_2=\Col_r(B)|_{U_2}$ (\lk{construction.15.1.7}{Construction\nobreakspace 15.1.7\null });
  \item\ilb{item:cmod-radial-partitions-central-piece-partition} on $\{r=\tau=0\}$, take the single piece $\{0\}\times\{0\}\times\Delta^p$;
  \item\ilb{item:cmod-radial-partitions-physical-boundary-piece-partition} on $\{r=1\}$, take $\partial_{\mathrm{mk}}(B)$.
\end{enumerate}
The \emph{radial reference} $\RadRef_k(B,M)$ is the partition of $D^n\times\DSt{k}\times\Delta^p$ whose pieces are $\{0\}\times\{0\}\times\Delta^p$, the pieces of $\partial_{\mathrm{mk}}(B)$ on $\{r=1\}$, and, on $\{r<1\}\setminus(\{0\}\times\{0\}\times\Delta^p)$, the unions of equivalence classes of pieces of $\mathcal P_1$ and $\mathcal P_2$ generated by nonempty intersection on $U_1\cap U_2$.
We write $\RadRef_k(\pi_k^{\mathrm{rad}}(E))$ for $\operatorname{RAtom}(\partial E)$ if $k=0$ and for $\RadRef_k(\partial E,d_0E)$ if $k\geq1$.
\end{construction}

Prescriptions~\lk{section*.1980}{\textup{{\textup  {(1)}}\null }} and~\lk{section*.1981}{\textup{{\textup  {(2)}}\null }} of \lk{construction.15.2.16}{Construction\nobreakspace 15.2.16\null } agree on $U_1\cap U_2=\{\lambda\tau<r<\tau\}$, and $\RadRef_k(B,M)$ does not depend on $\lambda$ (\lk{lemma.15.2.17}{Lemma\nobreakspace 15.2.17\null }).

\begin{lemma}[The prescriptions of a radial reference agree]
\label{lem:cmod-radial-reference-prescriptions}
Let $k\geq1$, $p\geq0$, and $(B,M)\in(\ProfTail_{n,k})_p$ (\lk{notation.15.2.11}{Notation\nobreakspace 15.2.11\null }), and put $\iota_0=\id_{\partial D^n}\times\abs{\delta^0}\times\id_{\Delta^p}$.
On $\{\lambda\tau<r<\tau\}$, the radial sampling maps (\lk{construction.15.1.5}{Construction\nobreakspace 15.1.5\null }) satisfy
\[
  \iota_0\Bigl(\Phi_r^{k-1}\bigl(x/\tau,\,T_{\geq2}/\tau,\,\samp_\tau(q)\bigr)\Bigr)=\Phi_r^k(x,T,q).
\]
Consequently, prescriptions~\lk{section*.1980}{\textup{{\textup  {(1)}}\null }} and~\lk{section*.1981}{\textup{{\textup  {(2)}}\null }} of \lk{construction.15.2.16}{Construction\nobreakspace 15.2.16\null } agree on $\{\lambda\tau<r<\tau\}$.
The radial reference $\RadRef_k(B,M)$ does not depend on $\lambda\in(r_M,1)$.
\end{lemma}
\begin{proof}[prf:cmod-radial-reference-prescriptions]
For $n=0$, the set $\{\lambda\tau<r<1,\ r>0\}$ is empty, so let $n\geq1$.

\emph{The overlap.}
On $W=\{\lambda\tau<r<\tau\}$, the sampled point $(x/\tau,T_{\geq2}/\tau,\samp_\tau(q))$ has radius $r/\tau>\lambda>r_M$, so $M=\Col_r(d_0B)$ there (\lk{definition.15.1.8}{Definition\nobreakspace 15.1.8\null }).
Because $r<\tau=T_1$, \lk{lemma.11.1.33}{Lemma\nobreakspace 11.1.33\null }\lk{section*.1258}{\textup{{\textup  {(i)}}\null }}, \lk{section*.1261}{\textup{{\textup  {(iv)}}\null }} give $\samp_{r/\tau}(\samp_\tau(q))=\samp_r(q)$ and
\[
  \frac{\Trunc_{r/\tau}(T_{\geq2}/\tau)}{r/\tau}=\frac{\Trunc_r(T_{\geq2})}{r},
  \qquad
  \frac{\Trunc_r(T)}{r}=\Bigl(1,\,\frac{\Trunc_r(T_{\geq2})}{r}\Bigr).
\]
Hence $\iota_0(\Phi_r^{k-1}(x/\tau,T_{\geq2}/\tau,\samp_\tau(q)))=\Phi_r^k(x,T,q)$ on $W$.
Since $\Ang(d_0B)=d_0\Ang(B)$ (\lk{section*.1625}{Lemma\nobreakspace 13.12.4\null \nobreakspace\textup{{\textup  {(ii)}}\null }}), prescriptions~\lk{section*.1980}{\textup{{\textup  {(1)}}\null }} and~\lk{section*.1981}{\textup{{\textup  {(2)}}\null }} coincide on $W$ (\lk{section*.1381}{Lemma\nobreakspace 13.3.3\null \nobreakspace\textup{{\textup  {(i)}}\null }}).

\emph{Independence of $\lambda$.}
Let $r_M<\lambda<\lambda'<1$, and put $U'_2=\{\lambda'\tau<r<1,\ r>0\}\subseteq U_2$.
Let $\mathcal P_1$ and $\mathcal P_2$ be the partitions of $U_1$ and $U_2$ in \lk{construction.15.2.16}{Construction\nobreakspace 15.2.16\null }.
The partition of $U'_2$ for $\lambda'$ is $\mathcal P_2|_{U'_2}$ (\lk{section*.1381}{Lemma\nobreakspace 13.3.3\null \nobreakspace\textup{{\textup  {(i)}}\null }}).
We claim that for every $C\in\mathcal P_2$, the set $C\cap U'_2$ is nonempty and connected and meets every piece of $\mathcal P_1$ that meets $C$.

Choose $1<c<1/\lambda'$.
For $z=(x,T,q)\in U_2$ and $t\in[0,1]$, put
\[
  H_t(z)=\bigl(x,\,\Trunc_{b_t}(T),\,q\bigr),
  \qquad
  b_t=(1-t)+t\min\{1,cr\}.
\]
Since $0<r<b_t\leq1$, the path $t\mapsto H_t(z)$ stays in one row, $\Trunc_r(\Trunc_{b_t}(T))=\Trunc_r(T)$, and $\Phi_r^k(H_t(z))=\Phi_r^k(z)$.
The first directed coordinate of $H_t(z)$ is $\min\{\tau,b_t\}$, which is at most $\tau$ and exceeds $r$ if $\tau>r$.
Hence the path stays in each of the sets $U_2$, $U'_2$, and $W$ that contains $z$.
If $z\in C$, the path therefore stays in $C$.
If also $z\in P$ for some $P\in\mathcal P_1$, the path stays in a single piece of $\mathcal P_2|_W=\mathcal P_1|_W$, and hence in $P$.
At $t=1$, $\lambda'\min\{\tau,cr\}\leq\lambda'cr<r$ gives $H_1(z)\in U'_2$.
Thus $H_1(C)$ is a nonempty connected subset of $C\cap U'_2$ that meets every $P\in\mathcal P_1$ meeting $C$, and every point of $C\cap U'_2$ is joined to $H_1(C)$ by a path in $C\cap U'_2$.
This proves the claim.

By the claim, $C\mapsto C\cap U'_2$ is a bijection from $\mathcal P_2$ onto $\mathcal P_2|_{U'_2}$ that preserves and reflects nonempty intersection with the pieces of $\mathcal P_1$.
Every point of $C\setminus U'_2$ satisfies $0<r\leq\lambda'\tau<\tau$ and therefore lies in a piece of $\mathcal P_1$ that meets $C$.
Hence corresponding equivalence classes in \lk{construction.15.2.16}{Construction\nobreakspace 15.2.16\null } have the same union, and $\lambda$ and $\lambda'$ yield the same partition $\RadRef_k(B,M)$.
\end{proof}

\begin{construction}[Gluing along $\{r=T_1\}$]
\label{con:cmod-core-gluing}
Keep the notation of \lk{notation.11.1.32}{Notation\nobreakspace 11.1.32\null } and \lk{convention.15.1.1}{Convention\nobreakspace 15.1.1\null }.
Let $n,k\geq1$ and $p\geq0$, and write $T_{\geq2}=(T_2,\ldots,T_k)$ on $\Delta^k$.
Let
\[
  b\colon\partial D^n\times\Delta^k\times\Delta^p\xrightarrow{\;\cong\;}\partial D^n\times\Delta^k\times\Delta^p,
  \qquad
  m\colon D^n\times\Delta^{k-1}\times\Delta^p\xrightarrow{\;\cong\;}D^n\times\Delta^{k-1}\times\Delta^p
\]
be PL automorphisms over $\Delta^k\times\Delta^p$ and $\Delta^{k-1}\times\Delta^p$, with spatial components $b_{\mathrm{sp}}$ and $m_{\mathrm{sp}}$.
By \lk{section*.1262}{Lemma\nobreakspace 11.1.33\null \nobreakspace\textup{{\textup  {(v)}}\null }}, the sample arguments below lie in the domains of $m_{\mathrm{sp}}$ and $b_{\mathrm{sp}}$.
The \emph{gluing of $m$ and $b$ along $\{r=T_1\}$} is the map $\operatorname{Glue}(m,b)(x,T,q)=(\operatorname{Glue}(m,b)_{\mathrm{sp}}(x,T,q),T,q)$ on $D^n\times\Delta^k\times\Delta^p$, where
\[
  \operatorname{Glue}(m,b)_{\mathrm{sp}}(x,T,q)=
  \left\{\begin{equations*}[l'l][t]
    T_1\,m_{\mathrm{sp}}\bigl(x/T_1,\,T_{\geq2}/T_1,\,\samp_{T_1}(q)\bigr), & r<T_1,\\
    r\,b_{\mathrm{sp}}\bigl(x/r,\,T/r,\,\samp_r(q)\bigr), & r\geq T_1,\ r>0,\\
    0, & r=T_1=0.
  \end{equations*}\right.
\]
\end{construction}

\begin{corollary}[Automorphisms glued along $\{r=T_1\}$]
\label{cor:cmod-core-shell}
Let $b$ and $m$ be as in \lk{construction.15.2.18}{Construction\nobreakspace 15.2.18\null }, preserving every signed face $\{x_i=\pm1\}$ of $D^n$ and satisfying
\[
  b_{\mathrm{sp}}\bigl(\theta,(1,Z),q\bigr)=m_{\mathrm{sp}}(\theta,Z,q)
  \qquad\bigl((\theta,Z,q)\in\partial D^n\times\Delta^{k-1}\times\Delta^p\bigr).
\]
\begin{enumerate}[label=\textup{(\roman*)}]
  \item\ilb{item:cmod-core-shell-gluing-piecewise-linear-automorphism} $\operatorname{Glue}(m,b)$ is a PL automorphism of $D^n\times\Delta^k\times\Delta^p$ over $\Delta^k\times\Delta^p$, with inverse $\operatorname{Glue}(m,b)^{-1}=\operatorname{Glue}(m^{-1},b^{-1})$.
  \item\ilb{item:cmod-core-shell-boundary-restrictions-preservation-signed-faces} $\operatorname{Glue}(m,b)$ restricts to $b$ on $\{r=1\}$ and to $m$ on $\{T_1=1\}$, and preserves every signed face $\{x_i=\pm1\}$ of $D^n$.
\end{enumerate}
\end{corollary}
\begin{proof}[prf:cmod-core-shell]
Apply \lk{lemma.15.1.16}{Lemma\nobreakspace 15.1.16\null }\lk{section*.1925}{\textup{{\textup  {(i)}}\null }}--\lk{section*.1926}{\textup{{\textup  {(ii)}}\null }} on $\{r\leq T_1\}$ over $\widehat B=\Delta^k\times\Delta^p$ with $h=T_1$, $\omega=T_{\geq2}$, and $X=Y=D^n\times\Delta^{k-1}\times\Delta^p$.
On $\{r\geq T_1\}$, apply \lk{lemma.15.1.17}{Lemma\nobreakspace 15.1.17\null } over $\widehat B=\{(h,T,q)\in[0,1]\times\Delta^k\times\Delta^p:T_1\leq h\}$ with $B'=\Delta^k\times\Delta^p$, $\omega=T$, $X=Y=\partial D^n\times\Delta^k\times\Delta^p$, $M=D^n\times\Delta^k\times\Delta^p$, and $\eta(x,T,q)=r$; the graph $h=r$ is preserved since $\norm{b_{\mathrm{sp}}}_\infty=1$.
Along $\{r=T_1>0\}$, we have $T/T_1=(1,T_{\geq2}/T_1)$ and $\samp_{T_1}(q)=\samp_r(q)$.
Hence the hypothesis $b_{\mathrm{sp}}(\theta,(1,Z),q)=m_{\mathrm{sp}}(\theta,Z,q)$ matches both formulas and their inverses there.
At $r=T_1=0$, we have $x=0$ and $T=0$.
Compact gluing (\lk{proposition.A.11.2}{Proposition\nobreakspace A.11.2\null }) yields mutually inverse PL automorphisms $\operatorname{Glue}(m,b)$ and $\operatorname{Glue}(m^{-1},b^{-1})$ over $\Delta^k\times\Delta^p$, proving~\lk{section*.1985}{\textup{{\textup  {(i)}}\null }}.
Setting $r=1$ or $T_1=1$ and using $\samp_1(q)=q$ recovers $b$, hence signed-face preservation, and $m$, proving~\lk{section*.1986}{\textup{{\textup  {(ii)}}\null }}.
\end{proof}

\begin{lemma}[Glued boundary and tail isomorphisms transport radial references]
\label{lem:cmod-radial-reference-transport}
Let $k\geq1$, $p\geq0$, and let $(B,M),(B',M')\in(\ProfTail_{n,k})_p$ (\lk{notation.15.2.11}{Notation\nobreakspace 15.2.11\null }).
Let
\[
  b\colon\partial_{\mathrm{mk}}(B)\xrightarrow{\;\cong\;}\partial_{\mathrm{mk}}(B')
  \quad\text{over }\DSt{k}\times\Delta^p,
  \qquad
  m\colon M\xrightarrow{\;\cong\;}M'
  \quad\text{over }\DSt{k-1}\times\Delta^p
\]
be face-preserving stratified PL isomorphisms satisfying $b_{\mathrm{sp}}(\theta,(1,Z),q)=m_{\mathrm{sp}}(\theta,Z,q)$ for every $(\theta,Z,q)\in\partial D^n\times\Delta^{k-1}\times\Delta^p$.
Let $\Upsilon$ be the gluing of $m$ and $b$ along $\{r=\tau\}$ (\lk{construction.15.2.18}{Construction\nobreakspace 15.2.18\null }) if $n\geq1$, and $\Upsilon=\id$ if $n=0$.
Then $\Upsilon$ is a face-preserving PL automorphism of $D^n\times\Delta^k\times\Delta^p$ over $\Delta^k\times\Delta^p$ satisfying $\Upsilon|_{\{r=1\}}=b$, $\Upsilon|_{\{\tau=1\}}=m$, and
\[
  \Upsilon\bigl(\RadRef_k(B,M)\bigr)=\RadRef_k(B',M').
\]
\end{lemma}
\begin{proof}[prf:cmod-radial-reference-transport]
For $n=0$, we have $B=B'$ and $m=\id$, so $M=M'$ and the assertions hold.
Let $n\geq1$.
By \lk{corollary.15.2.19}{Corollary\nobreakspace 15.2.19\null }\lk{section*.1985}{\textup{{\textup  {(i)}}\null }}--\lk{section*.1986}{\textup{{\textup  {(ii)}}\null }}, $\Upsilon$ is a face-preserving PL automorphism over $\Delta^k\times\Delta^p$ with $\Upsilon|_{\{r=1\}}=b$ and $\Upsilon|_{\{\tau=1\}}=m$.
In particular, $\Upsilon$ maps $\{r=1\}$ onto $\{r=1\}$ carrying $\partial_{\mathrm{mk}}(B)$ onto $\partial_{\mathrm{mk}}(B')$, and maps $\{r<1\}$ onto $\{r<1\}$.
By \lk{proposition.13.12.3}{Proposition\nobreakspace 13.12.3\null }, $b(\Ang(B))=\Ang(B')$.

\emph{Step~1: connectedness of the inner and outer pieces on $\{r<1\}$.}
For $(B,M)$ with $\lambda\in(r_M,1)$, consider on $\{r<1\}$ the partition $\mathring{\mathcal P}$ consisting of $Z_0=\{0\}\times\{0\}\times\Delta^p$, the sets
\[
  P_S^{<}=\bigl\{(x,T,q):r<\tau,\ (x/\tau,T_{\geq2}/\tau,\samp_\tau(q))\in S\bigr\}
  \qquad(S\in M^\circ),
\]
and the sets
\[
  \mathring P_L^{\geq}=\bigl\{(x,T,q):r\geq\tau,\ 0<r<1,\ (x/r,T/r,\samp_r(q))\in L\bigr\}
  \qquad(L\in\Ang(B)).
\]
For every $q'\in\Delta^p$ and $h\in(0,1]$, writing $Q'_j=\sum_{a=j}^p q'_a$ and $j_0=\min\{j:Q'_j<1\}$ (with $j_0=p+1$ if $q'=e_p$), the fibre $\{q\in\Delta^p:\samp_h(q)=q'\}$ is cut out by the linear equations $Q_j=hQ'_j$ ($j\geq j_0$) and inequalities $Q_j\geq h$ ($j<j_0$); hence it is a convex polytope containing $(1-h)e_0+hq'$.
Therefore every point $(x,(\tau,T_{\geq2}),q)\in P_S^{<}$ connects along a straight $q$-segment in $P_S^{<}$ to the image of the continuous map
\[
  S\times(0,1]\longrightarrow P_S^{<},
  \qquad
  (y,Z,q',\tau)\longmapsto\bigl(\tau y,\,(\tau,\tau Z),\,(1-\tau)e_0+\tau q'\bigr).
\]
Since $S\in M^\circ$ is connected, $P_S^{<}$ is nonempty and connected, lies in a single row, and is thus a single piece of $\mathcal P_1$ in \lk{construction.15.2.16}{Construction\nobreakspace 15.2.16\null }.
By the same argument with $L\times(0,1)\to\mathring P_L^{\geq}$, $(\theta,T',q',r)\mapsto(r\theta,rT',(1-r)e_0+rq')$, every $\mathring P_L^{\geq}$ is nonempty and connected.
Moreover, put $Q_L=\Phi_r^{-1}(L)\cap U_2$ for $L\in\Ang(B)$, where $U_2=\{\lambda\tau<r<1,\ r>0\}$.
Since $\Trunc_r(T)=T$ on $\{r\geq\tau\}$, we have $\mathring P_L^{\geq}=Q_L\cap\{r\geq\tau\}$.
For every $(x,T,q)\in Q_L\cap\{\lambda\tau<r<\tau\}$, the continuous path $s\mapsto(x,\Trunc_s(T),q)$ for $s\in[r,\tau]$ stays in one row and in $Q_L$ (as $\Trunc_r(\Trunc_s(T))=\Trunc_r(T)$ and $\lambda s\leq\lambda\tau<r$) and joins $(x,T,q)$ to $(x,\Trunc_r(T),q)\in\mathring P_L^{\geq}$.
Hence each $Q_L$ is connected and is a single piece of $\mathcal P_2$ in \lk{construction.15.2.16}{Construction\nobreakspace 15.2.16\null }.

\emph{Step~2: identifying $\RadRef_k(B,M)|_{\{r<1\}}$ with a coarsening $\mathring{\mathcal P}/{\sim}$.}
Let $\iota_0=\id_{\partial D^n}\times\abs{\delta^0}\times\id_{\Delta^p}\colon\partial D^n\times\Delta^{k-1}\times\Delta^p\hookrightarrow\partial D^n\times\Delta^k\times\Delta^p$.
Let $S\in M^\circ$ and $L\in\Ang(B)$.
We claim that $P_S^{<}\cap Q_L\neq\varnothing$ if and only if there exists $L_0\in\Ang(d_0B)$ such that $\iota_0(L_0)\subseteq L$ and $S=S_M(L_0)$ (\lk{lemma.15.2.14}{Lemma\nobreakspace 15.2.14\null }).

Let $\Theta_r$ be the radial trivialization for $d_0B=\partial M$ (\lk{construction.15.1.27}{Construction\nobreakspace 15.1.27\null }).
It preserves the evaluated strata of $\Ang(d_0B)$ (\lk{lemma.15.1.26}{Lemma\nobreakspace 15.1.26\null }), so for every $L_0\in\Ang(d_0B)$ and every $z'$ of radius $r'\in(0,1)$,
\[
  z'\in\Theta_r^{-1}\bigl(L_0\times(0,1)\bigr)
  \quad\iff\quad
  \Phi_r^{k-1}(z')\in L_0.
\]
The strata of $\Ang(d_0B)$ are the rowwise connected components of the sets $\iota_0^{-1}(L)$ for $L\in\Ang(B)$ (\lk{section*.1625}{Lemma\nobreakspace 13.12.4\null \nobreakspace\textup{{\textup  {(ii)}}\null }}), so $\iota_0(L_0)\subseteq L$ whenever $\iota_0(L_0)\cap L\neq\varnothing$.

Let $(x,T,q)\in P_S^{<}\cap Q_L$.
The point $z'=(x/\tau,T_{\geq2}/\tau,\samp_\tau(q))$ lies in $S$ and has radius $r'=r/\tau\in(\lambda,1)\subseteq(r_M,1)$.
Let $L_0\in\Ang(d_0B)$ contain $\Phi_r^{k-1}(z')$.
Then $z'\in S\cap\Theta_r^{-1}(L_0\times(r_M,1))$, so $S=S_M(L_0)$.
By \lk{lemma.15.2.17}{Lemma\nobreakspace 15.2.17\null }, $\iota_0(\Phi_r^{k-1}(z'))=\Phi_r^k(x,T,q)\in L$, so $\iota_0(L_0)\subseteq L$.

Conversely, let $\iota_0(L_0)\subseteq L$ and $S=S_M(L_0)$.
Choose $z'=(y,Z,q')\in\Theta_r^{-1}(L_0\times(\lambda,1))\subseteq S$ and $\tau\in(0,1)$, and put $(x,T,q)=(\tau y,(\tau,\tau Z),(1-\tau)e_0+\tau q')$.
Then $z'=(x/\tau,T_{\geq2}/\tau,\samp_\tau(q))$ and $r/\tau\in(\lambda,1)$, so $(x,T,q)\in P_S^{<}\cap U_2$.
By \lk{lemma.15.2.17}{Lemma\nobreakspace 15.2.17\null }, $\Phi_r^k(x,T,q)=\iota_0(\Phi_r^{k-1}(z'))\in L$, so $(x,T,q)\in Q_L$.

Let $\sim$ be the equivalence relation on $\mathring{\mathcal P}$ generated by $P_{S_M(L_0)}^{<}\sim\mathring P_L^{\geq}$ whenever $L_0\in\Ang(d_0B)$, $L\in\Ang(B)$, and $\iota_0(L_0)\subseteq L$.
The piece $Z_0$ is equivalent only to itself.
Since the sets $P_S^{<}$ partition $U_1$ and the sets $Q_L$ partition $U_2$, two distinct members of $\{P_S^{<}\}\cup\{Q_L\}$ intersect only if one is some $P_S^{<}$ and the other some $Q_L$.
By the claim, replacing each $Q_L$ by $\mathring P_L^{\geq}$ therefore carries the equivalence relation of \lk{construction.15.2.16}{Construction\nobreakspace 15.2.16\null } onto the restriction of $\sim$ to $\mathring{\mathcal P}\setminus\{Z_0\}$.
It preserves the union of each class, because every point of $Q_L\setminus\mathring P_L^{\geq}$ lies in $U_1$ and hence in some $P_S^{<}$ that meets $Q_L$.
Therefore $\RadRef_k(B,M)|_{\{r<1\}}=\mathring{\mathcal P}/{\sim}$ (\lk{definition.11.2.4}{Definition\nobreakspace 11.2.4\null }).

\emph{Step~3: transport by $\Upsilon$.}
Define $\mathring{\mathcal P}'$ and $\sim'$ on $\{r<1\}$ for $(B',M')$ in the same way.
On $Z_0=\{r=\tau=0\}$, $\Upsilon$ is the identity (\lk{construction.15.2.18}{Construction\nobreakspace 15.2.18\null }).
On $\{r<\tau\}$, $\Upsilon$ is the homogeneous evaluation of $m$ with $h=\tau$, $\omega=T_{\geq2}$, and base $\Delta^k\times\Delta^p$ (\lk{corollary.15.2.19}{Corollary\nobreakspace 15.2.19\null }).
Since $m$ and $m^{-1}$ preserve $\partial D^n$, their homogeneous evaluations preserve $\{r<\tau\}$, and restricting \lk{lemma.15.1.18}{Lemma\nobreakspace 15.1.18\null } to this region gives $\Upsilon(P_S^{<})=(P')_{m(S)}^{<}$.
On $\{r\geq\tau,\ r>0\}$, write $(x',T,q)=\Upsilon(x,T,q)$; the gluing formula gives $x'=r\,b_{\mathrm{sp}}(x/r,T/r,\samp_r(q))$.
Because $b$ preserves $\partial D^n$ and lies over $\Delta^k\times\Delta^p$, we have $\norm{x'}_\infty=r$ and $(x'/r,T/r,\samp_r(q))=b(x/r,T/r,\samp_r(q))$, so $\Upsilon(\mathring P_L^{\geq})\subseteq(\mathring P')_{b(L)}^{\geq}$.
The same calculation for $\Upsilon^{-1}=\operatorname{Glue}(m^{-1},b^{-1})$ (\lk{section*.1985}{Corollary\nobreakspace 15.2.19\null \nobreakspace\textup{{\textup  {(i)}}\null }}) gives equality.
Hence $\Upsilon$ maps $\mathring{\mathcal P}$ bijectively onto $\mathring{\mathcal P}'$ by
\[
  \Upsilon(Z_0)=Z_0,
  \qquad
  \Upsilon(P_S^{<})=(P')_{m(S)}^{<},
  \qquad
  \Upsilon(\mathring P_L^{\geq})=(\mathring P')_{b(L)}^{\geq}.
\]
Because $m|_{\partial D^n\times\Delta^{k-1}\times\Delta^p}=d_0b$ satisfies $\iota_0\circ d_0b=b\circ\iota_0$, for every $L_0\in\Ang(d_0B)$ and $L\in\Ang(B)$ we have $\iota_0(L_0)\subseteq L\iff\iota_0((d_0b)(L_0))\subseteq b(L)$.
By \lk{lemma.15.2.15}{Lemma\nobreakspace 15.2.15\null } applied to $m\colon M\xrightarrow{\cong}M'$, we have $m(S_M(L_0))=S_{M'}((d_0b)(L_0))$.
Hence $\Upsilon$ carries the generating relation of $\sim$ bijectively onto that of $\sim'$.
Because $\Upsilon$ is a homeomorphism, it commutes with unions of classes and with connected components (\lk{definition.11.2.4}{Definition\nobreakspace 11.2.4\null }), so $\Upsilon(\RadRef_k(B,M)|_{\{r<1\}})=\Upsilon(\mathring{\mathcal P}/{\sim})=\mathring{\mathcal P}'/{\sim'}=\RadRef_k(B',M')|_{\{r<1\}}$.
Combining with $\{r=1\}$ gives $\Upsilon(\RadRef_k(B,M))=\RadRef_k(B',M')$.
\end{proof}

\begin{lemma}[Radial atoms split over $\Delta^p$]
\label{lem:cmod-radial-atom-splitting}
Let $p\geq0$, let $B\in\ProfOp_{n,0,p}$, and let $J^\partial\colon\partial_{\mathrm{mk}}(B|_{e_0})\times\Delta^p\xrightarrow{\cong}\partial_{\mathrm{mk}}(B)$ be a face-preserving stratified PL isomorphism over $\Delta^p$ with spatial component $b^{\mathrm{sp}}$ (for $n\geq1$, for instance, the normalized splitting of \lk{section*.1624}{Lemma\nobreakspace 13.12.4\null \nobreakspace\textup{{\textup  {(i)}}\null }}).
Define $\widehat J\colon D^n\times\Delta^p\to D^n\times\Delta^p$ by
\[
  \widehat J(x,q)=
  \left\{\begin{equations*}[l'l][t]
    \bigl(r\,b^{\mathrm{sp}}(x/r,\samp_r(q)),\,q\bigr), & x\neq0,\\
    (0,q), & x=0.
  \end{equations*}\right.
\]
Then $\widehat J$ is a face-preserving PL automorphism of $D^n\times\Delta^p$ over $\Delta^p$ satisfying $\widehat J|_{\{r=1\}}=J^\partial$ and $\widehat J(\operatorname{RAtom}(B|_{e_0})\times\Delta^p)=\operatorname{RAtom}(B)$.
\end{lemma}
\begin{proof}[prf:cmod-radial-atom-splitting]
For $n=0$, both radial atoms have the single piece $\{0\}\times\Delta^p$ and $\widehat J=\id$, so let $n\geq1$.
Since $\partial_{\mathrm{mk}}$ and $\Ang$ commute with base change along $\Delta^p\to\Delta^0$ (\lk{section*.1625}{Lemma\nobreakspace 13.12.4\null \nobreakspace\textup{{\textup  {(ii)}}\null }}), \lk{proposition.13.12.3}{Proposition\nobreakspace 13.12.3\null } shows that $J^\partial$ carries $\Ang(B|_{e_0})\times\Delta^p$ onto $\Ang(B)$.
In \lk{hypothesis.15.1.15}{Hypothesis\nobreakspace 15.1.15\null }, take $F=J^\partial$, $X=Y=\partial D^n\times\Delta^p$, $\widehat B=[0,1]\times\Delta^p$, $h(t,q)=t$, and $\omega=0$.
Since $J^\partial$ and its inverse preserve $\partial D^n\times\Delta^p$, their homogeneous evaluations preserve the graph of $\eta(x,q)=r$ on $D^n\times\Delta^p$.
By \lk{section*.1926}{Lemma\nobreakspace 15.1.16\null \nobreakspace\textup{{\textup  {(ii)}}\null }} and \lk{lemma.15.1.17}{Lemma\nobreakspace 15.1.17\null } with $B'=\Delta^p$ and $M=D^n\times\Delta^p$, $\widehat J$ is a face-preserving PL automorphism of $D^n\times\Delta^p$ over $\Delta^p$ that fixes $\{0\}\times\Delta^p$ pointwise.
It restricts to $J^\partial$ at $r=1$, because $\samp_1(q)=q$.
By \lk{lemma.15.1.18}{Lemma\nobreakspace 15.1.18\null }, it carries $\operatorname{RAtom}(B|_{e_0})\times\Delta^p$ onto $\operatorname{RAtom}(B)$.
\end{proof}

\begin{construction}[The outer boundary partition of a profile--tail pair]
\label{con:cmod-outer-trace}
For $k\geq1$ and $(B,M)\in(\ProfTail_{n,k})_0$ (\lk{notation.15.2.11}{Notation\nobreakspace 15.2.11\null }), define the \emph{outer boundary partition} $\partial_\Gamma(B,M)$ of $\Gamma$ (\lk{notation.15.2.1}{Notation\nobreakspace 15.2.1\null }) to consist of:
\begin{enumerate}[label=\textup{(\arabic*)}]
  \item the rowwise connected components of the intersections of the pieces of $\partial_{\mathrm{mk}}(B)$ with the outer faces in $\partial D^n\times\Delta^k$;
  \item the strata of $M^\circ$ in $\mathring D^n\times\Delta^{k-1}$, placed on $\mathring D^n\times\{\tau=1\}$.
\end{enumerate}
\end{construction}

\begin{lemma}[The outer-boundary trace of a normal radial family]
\label{lem:cmod-outer-trace-family}
Let $k\geq1$ and $E\in\Rad_{n,k,0}$ (\lk{definition.15.1.8}{Definition\nobreakspace 15.1.8\null }).
Then $\partial_\Gamma E=\partial_\Gamma(\partial E,d_0E)$ (\lk{notation.15.2.8}{Notation\nobreakspace 15.2.8\null }, \lk{construction.15.2.22}{Construction\nobreakspace 15.2.22\null }), and this partition of $\Gamma$ is triangulated.
\end{lemma}
\begin{proof}[prf:cmod-outer-trace-family]
On $\partial D^n\times\Delta^k$, the pieces of $E$ are those of $\partial_{\mathrm{mk}}(\partial E)$ (\lk{construction.15.1.7}{Construction\nobreakspace 15.1.7\null }), so both partitions agree on the outer faces in $\partial D^n\times\Delta^k$.
The face inclusion $\abs{\delta^0}$ maps $\Row_j^{k-1}$ onto $\Row_{j+1}^k\cap\{\tau=1\}$ for $0\leq j<k$ (\lk{lemma.13.4.2}{Lemma\nobreakspace 13.4.2\null }).
Hence the strata of $(d_0E)^\circ$, placed on $\mathring D^n\times\{\tau=1\}$, are the rowwise connected components of the intersections of the pieces of $E$ with this outer face (\lk{definition.13.3.2}{Definition\nobreakspace 13.3.2\null }).

Since $E\in\PLStrat$ is a triangulated partition (\lk{lemma.11.5.3}{Lemma\nobreakspace 11.5.3\null }), so is $\partial_\Gamma E$ (\lk{lemma.15.2.2}{Lemma\nobreakspace 15.2.2\null }).
\end{proof}

\begin{lemma}[Affine row-preserving maps transport coordinate-flag row germs]
\label{lem:cmod-affine-transport-row-germs}
Let $k\geq0$, and let $\theta$ be an affine PL automorphism of $\R^n\times\DCone^{\mathrm{cum}}_k$ preserving every row $(\DCone^{\mathrm{cum}}_k)_j$ ($0\leq j\leq k$) such that, for every $0\leq d\leq n$ and every $0\leq j\leq k$, there exists an affine PL automorphism $\theta_d$ of $\R^d\times(\DCone^{\mathrm{cum}}_k)_j$ satisfying $(\last_d x,T)\circ\theta=\theta_d\circ(\last_d x,T)$ on $\R^n\times(\DCone^{\mathrm{cum}}_k)_j$.
For every open subset $U'\subseteq\R^n\times\DCone^{\mathrm{cum}}_k$ and every coordinate-flag row germ $\mathcal G$ on $\theta(U')$ (\lk{definition.13.4.5}{Definition\nobreakspace 13.4.5\null }), the pullback $\theta^*\mathcal G$ is a coordinate-flag row germ on $U'$.
\end{lemma}
\begin{proof}[prf:cmod-affine-transport-row-germs]
By \lk{section*.1383}{Lemma\nobreakspace 13.3.3\null \nobreakspace\textup{{\textup  {(iii)}}\null }}, $\theta^*\mathcal G\in\PLStrat$ refines the rows of $\DCone^{\mathrm{cum}}_k$.
For every point of $U'$ in row~$j$ and every row chart $\varphi\colon V\times\Cone(L)\xrightarrow{\cong}\mathcal G|_O$ of spatial dimension $d$ at its image (\lk{definition.13.2.16}{Definition\nobreakspace 13.2.16\null }), conjugating $\varphi$ by $\theta^{-1}$ and $\theta_d^{-1}$ yields a row chart of $\theta^*\mathcal G$ of spatial dimension $d$ over $(\DCone^{\mathrm{cum}}_k)_j$, so $\theta^*\mathcal G$ is a coordinate-flag row germ on $U'$ (\lk{definition.13.4.5}{Definition\nobreakspace 13.4.5\null }).
\end{proof}

\begin{lemma}[Row charts of open restrictions]
\label{lem:cmod-row-chart-localization}
Let $S$ be a connected PL manifold with boundary, let $\mathcal E\in\PLStrat$ be a partition of an open subset $U\subseteq\R^n\times S$, and let $O\subseteq U$ be open.
Then every row chart of $\mathcal E|_O$ at a point $z\in O$ (\lk{definition.13.2.16}{Definition\nobreakspace 13.2.16\null }) is a row chart of $\mathcal E$ at $z$.
\end{lemma}
\begin{proof}[prf:cmod-row-chart-localization]
Let $\varphi\colon V\times\Cone(L)\xrightarrow{\cong}(\mathcal E|_O)|_W$ be a row chart of $\mathcal E|_O$ at $z$, and let $A$ be the stratum of $\mathcal E$ containing $z$.
Then $(\mathcal E|_O)|_W=\mathcal E|_W$ (\lk{section*.1381}{Lemma\nobreakspace 13.3.3\null \nobreakspace\textup{{\textup  {(i)}}\null }}), so it remains to show $\varphi(V\times\{0\})=A\cap W$.
The set $\varphi(V\times\{0\})$ is a connected component of $A\cap W$ (\lk{definition.11.2.44}{Definition\nobreakspace 11.2.44\null }).
Since $A\cap W$ is open in the manifold $A$ of pure dimension $\dim A$ (\lk{section*.1296}{Proposition\nobreakspace 11.2.31\null \nobreakspace\textup{{\textup  {(i)}}\null }}), each of its components has dimension $\dim A=\dim V$.
Every other piece of $\mathcal E|_W$ is the image of $V\times(0,\infty)L_q$ for a piece $L_q$ of $L$ (\lk{definition.11.2.15}{Definition\nobreakspace 11.2.15\null }) and has dimension greater than $\dim V$, so it is not contained in $A$.
\end{proof}

\begin{lemma}[Radial references split over $\Delta^p$]
\label{lem:cmod-radial-reference-splitting}
Let $n,k\geq1$, $p\geq0$, and $(B,M)\in(\ProfTail_{n,k})_p$ (\lk{notation.15.2.11}{Notation\nobreakspace 15.2.11\null }), and put $B_0=B|_{e_0}$ and $M_0=M|_{e_0}$.
There exist face-preserving stratified PL isomorphisms
\[
  b\colon\partial_{\mathrm{mk}}(B_0)\times\Delta^p\xrightarrow{\;\cong\;}\partial_{\mathrm{mk}}(B)
  \quad\text{over }\DSt{k}\times\Delta^p,
  \qquad
  m\colon M_0\times\Delta^p\xrightarrow{\;\cong\;}M
  \quad\text{over }\DSt{k-1}\times\Delta^p
\]
satisfying $b_{\mathrm{sp}}(\theta,(1,Z),q)=m_{\mathrm{sp}}(\theta,Z,q)$ for every $(\theta,Z,q)\in\partial D^n\times\Delta^{k-1}\times\Delta^p$.
Their gluing $\Upsilon$ along $\{r=\tau\}$ (\lk{construction.15.2.18}{Construction\nobreakspace 15.2.18\null }) carries $\RadRef_k(B_0,M_0)\times\Delta^p$ onto $\RadRef_k(B,M)$ (\lk{construction.15.2.16}{Construction\nobreakspace 15.2.16\null }).
\end{lemma}
\begin{proof}[prf:cmod-radial-reference-splitting]
Let $b$ be the splitting of \lk{section*.1624}{Lemma\nobreakspace 13.12.4\null \nobreakspace\textup{{\textup  {(i)}}\null }} with $b|_{e_0}=\id$.
Its restriction $d_0b$ to $\{\tau=1\}$ carries $\partial_{\mathrm{mk}}(d_0B_0)\times\Delta^p$ onto $\partial_{\mathrm{mk}}(d_0B)$ and $\Ang(d_0B_0)\times\Delta^p$ onto $\Ang(d_0B)$ (\lk{section*.1625}{Lemma\nobreakspace 13.12.4\null \nobreakspace\textup{{\textup  {(ii)}}\null }}).
Let $r_M$ be a radial collar radius of $M$, and let $\widehat{d_0b}$ be the homogenization of $d_0b$ at mass $r$ on $\{r_M\leq r\leq1\}\times\Delta^{k-1}\times\Delta^p$ with directed vector $\Trunc_r(T')$.
By \lk{section*.1926}{Lemma\nobreakspace 15.1.16\null \nobreakspace\textup{{\textup  {(ii)}}\null }}, \lk{lemma.15.1.17}{Lemma\nobreakspace 15.1.17\null }, and \lk{lemma.15.1.18}{Lemma\nobreakspace 15.1.18\null }, $\widehat{d_0b}$ is a face-preserving PL automorphism over $\Delta^{k-1}\times\Delta^p$ that is the identity over $e_0$ and carries $\Col_r(d_0B_0)\times\Delta^p$ onto $\Col_r(d_0B)$.
Since $M=\Col_r(d_0B)$ on $\{r\geq r_M\}$, it maps each stratum of $M_0|_{\{r>r_M\}}$, multiplied by $\Delta^p$, into a single stratum of $M$.
Hence it is a prescribed product of $M\to\Delta^p$ on $\{r>r_M\}$ with compact part $\{r\geq(1+r_M)/2\}$ (\lk{definition.12.1.3}{Definition\nobreakspace 12.1.3\null }), and it supplies local products there.

On $\mathring D^n\times\DSt{k-1}\times\Delta^p$, the family $M$ is a coordinate-flag row germ (\lk{lemma.13.4.45}{Lemma\nobreakspace 13.4.45\null }).
In a product chart of \lk{section*.1457}{Theorem\nobreakspace 13.4.39\null \nobreakspace\textup{{\textup  {(i)}}\null }}, shrink $V\subseteq\R^a\times\Delta^p$ to a product $V_x\times J$ and absorb $V_x$ into the fibre.
This gives local products of $M\to\Delta^p$ preserving $\pr_{\Delta^{k-1}}$ and all strata (\lk{definition.12.1.1}{Definition\nobreakspace 12.1.1\null }).
The map $M\to\Delta^p$ is proper because its domain is compact.
By \lk{theorem.12.1.12}{Theorem\nobreakspace 12.1.12\null } and \lk{lemma.12.1.5}{Lemma\nobreakspace 12.1.5\null }, there is a PL homeomorphism $m\colon M_0\times\Delta^p\xrightarrow{\cong}M$ over $\Delta^{k-1}\times\Delta^p$ that is the identity over $e_0$, agrees with $\widehat{d_0b}$ on $\{r\geq(1+r_M)/2\}$, and maps $(S\cap\{q=e_0\})\times\Delta^p$ onto $S$ for every stratum $S$ of $M$.
Each slice $S\cap\{q=e_0\}$ is therefore connected and is a stratum of $M_0$, so $m$ is a face-preserving stratified PL isomorphism.
It restricts to $d_0b$ on $\{r=1\}$.

Let $\sigma_0\colon[p]\to[0]$ be the unique ordinal map.
The marked boundary, the radial collar, and the first prescription of \lk{construction.15.2.16}{Construction\nobreakspace 15.2.16\null } for $(\abs{\sigma_0}^*B_0,\abs{\sigma_0}^*M_0)$ are the products with $\Delta^p$ of those for $(B_0,M_0)$ (\lk{section*.1625}{Lemma\nobreakspace 13.12.4\null \nobreakspace\textup{{\textup  {(ii)}}\null }}, \lk{section*.1953}{Lemma\nobreakspace 15.1.31\null \nobreakspace\textup{{\textup  {(iii)}}\null }}), so $\RadRef_k(\abs{\sigma_0}^*B_0,\abs{\sigma_0}^*M_0)=\RadRef_k(B_0,M_0)\times\Delta^p$.
The last assertion is \lk{lemma.15.2.20}{Lemma\nobreakspace 15.2.20\null } for $b$ and $m$.
\end{proof}

\begin{lemma}[Radial references restrict to their prescriptions]
\label{lem:cmod-radial-reference-restrictions}
Let $n,k\geq1$, $p\geq0$, and $(B,M)\in(\ProfTail_{n,k})_p$, and let $\lambda$, $U_1$, $U_2$, $\mathcal P_1$, and $\mathcal P_2$ be as in \lk{construction.15.2.16}{Construction\nobreakspace 15.2.16\null }.
\begin{enumerate}[label=\textup{(\roman*)}]
  \item\ilb{item:cmod-radial-reference-restrictions-conical} The partitions $\mathcal P_1$, $\mathcal P_2$, and $\RadRef_k(B,M)|_{U_1\cup U_2}$ belong to $\PLStrat$.
  \item\ilb{item:cmod-radial-reference-restrictions-prescriptions} One has $\RadRef_k(B,M)|_{U_1}=\mathcal P_1$ and $\RadRef_k(B,M)|_{U_2}=\mathcal P_2$, and $\RadRef_k(B,M)=\Col_r(B)$ on $\{\lambda\tau<r\leq1\}$.
\end{enumerate}
\end{lemma}
\begin{proof}[prf:cmod-radial-reference-restrictions]
\emph{Step~1: the partition $\mathcal P_1$.}
Let $B_0$, $M_0$, $b$, $m$, and $\Upsilon$ be as in \lk{lemma.15.2.26}{Lemma\nobreakspace 15.2.26\null }.
Choose a finite geometric triangulation of $D^n\times\Delta^{k-1}$ compatible with the strata of $M_0$ (\lk{lemma.11.5.3}{Lemma\nobreakspace 11.5.3\null }, \lk{proposition.A.11.8}{Proposition\nobreakspace A.11.8\null }), place it at $\{\tau=1\}$, and cone it from $(0,0)$.
This identifies $\{r\leq\tau,\ \tau>0\}\subseteq D^n\times\Delta^k$ with a punctured closed unit cone.
By \lk{lemma.11.2.23}{Lemma\nobreakspace 11.2.23\null }, a PL isomorphism onto $(0,1]\times(D^n\times\Delta^{k-1})$ carries the union of the rays over each stratum $S$ of $M_0$ onto $(0,1]\times S$.
These unions for $S$ in $M_0^\circ$ are the pieces of the partition $\mathcal P_1$ for $(B_0,M_0)$.
This partition is therefore isomorphic to $(0,1]\times M_0^\circ$ and belongs to $\PLStrat$ (\lk{lemma.11.2.36}{Lemma\nobreakspace 11.2.36\null }, \lk{lemma.11.2.37}{Lemma\nobreakspace 11.2.37\null }).

Put $f(x,T,q)=(x/\tau,T_{\geq2}/\tau,\samp_\tau(q))$ on $U_1$.
The partition $\mathcal P_1$ for $(\abs{\sigma_0}^*B_0,\abs{\sigma_0}^*M_0)$, with $\sigma_0\colon[p]\to[0]$, is the product of the previous partition with $\Delta^p$, so it belongs to $\PLStrat$ (\lk{lemma.11.2.40}{Lemma\nobreakspace 11.2.40\null }).
By \lk{construction.15.2.18}{Construction\nobreakspace 15.2.18\null }, $\Upsilon(U_1)=U_1$ and $f\circ\Upsilon=m\circ f$ on $U_1$, so $\Upsilon$ carries this product onto $\mathcal P_1$ for $(B,M)$.
Hence $\mathcal P_1\in\PLStrat$ (\lk{section*.1383}{Lemma\nobreakspace 13.3.3\null \nobreakspace\textup{{\textup  {(iii)}}\null }}).

\emph{Step~2: the partition $\mathcal P_2$.}
By \lk{section*.1945}{Lemma\nobreakspace 15.1.28\null \nobreakspace\textup{{\textup  {(vi)}}\null }}, $\Col_r(B)|_{\{0<r<1\}}$ is isomorphic to $\Ang(B)\times(0,1)$, which belongs to $\PLStrat$ (\lk{section*.1620}{Lemma\nobreakspace 13.12.2\null \nobreakspace\textup{{\textup  {(i)}}\null }}, \lk{lemma.11.2.37}{Lemma\nobreakspace 11.2.37\null }).
Hence $\mathcal P_2\in\PLStrat$ (\lk{lemma.11.2.36}{Lemma\nobreakspace 11.2.36\null }).

\emph{Step~3: gluing.}
Put $X=U_1\cup U_2$ and choose $\lambda<a<1$.
The closed subpolyhedra $X\cap\{r\leq a\tau\}$ and $X\cap\{r\geq a\tau\}$ cover $X$ and lie in $U_1$ and $U_2$, respectively, because $\max\{r,\tau\}>0$ on $X$.
The partitions $\mathcal P_1$ and $\mathcal P_2$ agree on $U_1\cap U_2$ (\lk{lemma.15.2.17}{Lemma\nobreakspace 15.2.17\null }).
By \lk{lemma.13.3.6}{Lemma\nobreakspace 13.3.6\null }, the unions of the equivalence classes in \lk{construction.15.2.16}{Construction\nobreakspace 15.2.16\null } form an object of $\PLStrat$ on $X$ that restricts to $\mathcal P_1$ on $U_1$ and to $\mathcal P_2$ on $U_2$.
Both $\RadRef_k(B,M)$ and $\Col_r(B)$ contain the pieces of $\partial_{\mathrm{mk}}(B)$ on $\{r=1\}$, so they agree on $\{\lambda\tau<r\leq1\}$.
\end{proof}

\begin{proposition}[Radial references are normal radial families with prescribed boundary and tail]
\label{prop:cmod-radial-references}
Let $p\geq0$.
\begin{enumerate}[label=\textup{(\roman*)}]
  \item\ilb{item:cmod-radial-references-atomic-boundaries} For every $B\in\ProfOp_{n,0,p}$, one has $\operatorname{RAtom}(B)\in(\Cone^{\mathrm{rad}}_n)_p\subseteq\Rad_{n,0,p}$ (\lk{construction.15.1.10}{Construction\nobreakspace 15.1.10\null }, \lk{definition.15.1.35}{Definition\nobreakspace 15.1.35\null }), $\partial\operatorname{RAtom}(B)=B$, and for every ordinal map $\sigma\colon[p']\to[p]$, $\abs{\sigma}^*\operatorname{RAtom}(B)=\operatorname{RAtom}(\abs{\sigma}^*B)$.
  \item\ilb{item:cmod-radial-references-higher-faces} For every $k\geq1$ and every $(B,M)\in(\ProfTail_{n,k})_p$ (\lk{notation.15.2.11}{Notation\nobreakspace 15.2.11\null }), one has $\RadRef_k(B,M)\in\Rad_{n,k,p}$ (\lk{construction.15.2.16}{Construction\nobreakspace 15.2.16\null }),
  \[
    \partial\RadRef_k(B,M)=B,\qquad
    e_0^*\RadRef_k(B,M)=\operatorname{RAtom}(e_0^*B),\qquad
    d_0\RadRef_k(B,M)=M,
  \]
  and for every ordinal map $\sigma\colon[p']\to[p]$, $\abs{\sigma}^*\RadRef_k(B,M)=\RadRef_k(\abs{\sigma}^*B,\abs{\sigma}^*M)$.
\end{enumerate}
\end{proposition}
\begin{proof}[prf:cmod-radial-references]
\emph{Dimension $n=0$.}
The row partition is the only element of $\Rad_{0,k,p}$ (\lk{definition.15.1.8}{Definition\nobreakspace 15.1.8\null }), and base change along ordinal maps preserves row partitions.
The atom has the single piece $\{0\}\times\Delta^p$, and its vertex fibres are face-marked abstract cones via $\id_{D^0}$.
For $k\geq1$, the set $U_2$ of \lk{construction.15.2.16}{Construction\nobreakspace 15.2.16\null } is empty, and $T\mapsto T_{\geq2}/\tau$ maps $\Row_j^k$ into $\Row_{j-1}^{k-1}$ for $1\leq j\leq k$, so $\RadRef_k(B,M)$ is the row partition.
Both assertions follow, so let $n\geq1$.

\emph{Assertion~\lk{section*.1997}{\textup{{\textup  {(i)}}\null }}.}
For $p=0$, choose a finite geometric triangulation $\mathcal T$ of $\partial D^n$ compatible with $\partial_{\mathrm{mk}}(B)$ refining a linear triangulation of the faces of $\partial D^n$ (\lk{section*.1621}{Lemma\nobreakspace 13.12.2\null \nobreakspace\textup{{\textup  {(ii)}}\null }}, \lk{section*.1240}{Lemma\nobreakspace 11.1.13\null \nobreakspace\textup{{\textup  {(i)}}\null }}); coning $\mathcal T$ from $0$ yields the compatible triangulation $\{0\}*\mathcal T$ of $\operatorname{RAtom}(B)$.
On $\{r<1\}$, the coned simplices identify $\operatorname{RAtom}(B)$ with the open radial truncation of the cone on $\Ang(B)\in\PLStrat$ (\lk{construction.15.1.10}{Construction\nobreakspace 15.1.10\null }, \lk{section*.1620}{Lemma\nobreakspace 13.12.2\null \nobreakspace\textup{{\textup  {(i)}}\null }}).
Hence $\operatorname{RAtom}(B)$ has a basic chart at $0$.
Away from $0$, \lk{lemma.15.1.30}{Lemma\nobreakspace 15.1.30\null } supplies basic charts up to the marked boundary.
Together with the cone triangulation, this gives $\operatorname{RAtom}(B)\in\PLStrat$ (\lk{lemma.11.3.11}{Lemma\nobreakspace 11.3.11\null }).

For $p\geq0$, let $J^\partial\colon\partial_{\mathrm{mk}}(B|_{e_0})\times\Delta^p\xrightarrow{\cong}\partial_{\mathrm{mk}}(B)$ be the normalized splitting of \lk{section*.1624}{Lemma\nobreakspace 13.12.4\null \nobreakspace\textup{{\textup  {(i)}}\null }}.
By \lk{lemma.15.2.21}{Lemma\nobreakspace 15.2.21\null }, the homogenized map $\widehat J$ is a face-preserving PL automorphism over $\Delta^p$ carrying $\operatorname{RAtom}(B|_{e_0})\times\Delta^p$ onto $\operatorname{RAtom}(B)$.
Hence $\operatorname{RAtom}(B)\in\PLStrat$ (\lk{lemma.11.2.40}{Lemma\nobreakspace 11.2.40\null }, \lk{section*.1383}{Lemma\nobreakspace 13.3.3\null \nobreakspace\textup{{\textup  {(iii)}}\null }}).
Put $L=\Ang(B|_{e_0})$.
In the coned coordinates of $\{r<1\}$, precomposing $\widehat J|_{\{r<1\}}$ with the shrinking $\operatorname{sh}_1\times\id_{\Delta^p}$ of \lk{lemma.11.2.24}{Lemma\nobreakspace 11.2.24\null } gives a row chart with base $\Delta^p$, link $L$, and central section $\{0\}\times\Delta^p$.
At the remaining points of $\{r<1\}$, \lk{section*.1949}{Lemma\nobreakspace 15.1.30\null \nobreakspace\textup{{\textup  {(iii)}}\null }} and \lk{lemma.15.2.25}{Lemma\nobreakspace 15.2.25\null } supply row charts.
By \lk{corollary.13.4.44}{Corollary\nobreakspace 13.4.44\null }, $\operatorname{RAtom}(B)^\circ$ is flagged-stratified.
By \lk{construction.15.1.10}{Construction\nobreakspace 15.1.10\null }, $\operatorname{RAtom}(B)=\Col_r(B)$ on $\{0<r\leq1\}$, in particular on $\{r\geq1/2\}$.
Hence $1/2$ is a radial collar radius of $\operatorname{RAtom}(B)$ and $\partial\operatorname{RAtom}(B)=B$.
By \lk{section*.1260}{Lemma\nobreakspace 11.1.33\null \nobreakspace\textup{{\textup  {(iii)}}\null }}, $\operatorname{RAtom}(B)|_{e_j}=\operatorname{RAtom}(B|_{e_j})$ is a face-marked abstract cone via $\id_{D^n}$, so $\operatorname{RAtom}(B)\in(\Cone^{\mathrm{rad}}_n)_p$.
External naturality follows from \lk{construction.15.1.10}{Construction\nobreakspace 15.1.10\null } and \lk{section*.1953}{Lemma\nobreakspace 15.1.31\null \nobreakspace\textup{{\textup  {(iii)}}\null }}.

\emph{Assertion~\lk{section*.1998}{\textup{{\textup  {(ii)}}\null }}. Step~1: conicality of the reference partition.}
Put $B_0=B|_{e_0}$ and $M_0=M|_{e_0}$, and let $\hat r(x,T)=\max\{r,\tau\}$ and $\Gamma=\{\hat r=1\}$ be as in \lk{notation.15.2.1}{Notation\nobreakspace 15.2.1\null }.
Choose a finite geometric triangulation of $\Gamma$ refining a linear triangulation of the signed spatial faces at $r=1$ and the face $\{\tau=1\}$, compatible with $\partial_{\mathrm{mk}}(B_0)$ on the former and with $M_0$ on the latter (\lk{section*.1240}{Lemma\nobreakspace 11.1.13\null \nobreakspace\textup{{\textup  {(i)}}\null }}, \lk{proposition.A.11.8}{Proposition\nobreakspace A.11.8\null }).
On the intersection, the two marked partitions agree because $d_0B_0=\partial M_0$.
Coning the triangulation from $(0,0)$ gives a compatible finite triangulation of $\RadRef_k(B_0,M_0)$ and a finite fan on $\R^n\times\DCone^{\mathrm{cum}}_k$, with $\hat r$ linear on each cone.
Define a label map $\ell$ on $\R^n\times\DCone^{\mathrm{cum}}_k$ by assigning $(0,0)$ a separate label and assigning to every nonzero $v\in\R^n\times\DCone^{\mathrm{cum}}_k$ the piece of $\RadRef_k(B_0,M_0)|_{\{\hat r<1\}}$ containing $\mu v$ for some $\mu>0$ with $\hat r(\mu v)<1$.
This label is independent of the choice of $\mu$ by the homogeneous sampling formulas of \lk{construction.15.2.16}{Construction\nobreakspace 15.2.16\null } at $p=0$ and \lk{lemma.15.2.17}{Lemma\nobreakspace 15.2.17\null }.
We verify that $\ell$ is constant on relative interiors of simplices of the triangulation of $\Gamma$:
\begin{enumerate}[label=\textup{(\arabic*)}]
  \item on $\{r=1,\ \tau<1\}$, every simplex interior lies in a single stratum of $\partial_{\mathrm{mk}}(B_0)$ and hence in a single stratum of $\Ang(B_0)$, where $\ell$ is constant by prescription~\lk{section*.1981}{\textup{{\textup  {(2)}}\null }} of \lk{construction.15.2.16}{Construction\nobreakspace 15.2.16\null };
  \item on $\{r=\tau=1\}$, for every $\mu\in(0,1)$ the point $\mu v$ satisfies $\lambda\tau<r<1$, so $\ell(v)$ is again determined by prescription~\lk{section*.1981}{\textup{{\textup  {(2)}}\null }} of \lk{construction.15.2.16}{Construction\nobreakspace 15.2.16\null } and is constant on each stratum of $\Ang(B_0)$;
  \item on $\{\tau=1,\ r<1\}$, every simplex interior lies in a single stratum of $M_0^\circ$, where $\ell$ is constant by prescription~\lk{section*.1980}{\textup{{\textup  {(1)}}\null }} of \lk{construction.15.2.16}{Construction\nobreakspace 15.2.16\null }.
\end{enumerate}
Hence $\ell$ is constant on relative interiors of all cones of the fan.

On $\{0<\hat r<1\}$, the label loci are the pieces of $\RadRef_k(B_0,M_0)|_{\{0<\hat r<1\}}\in\PLStrat$ (\lk{section*.1994}{Lemma\nobreakspace 15.2.27\null \nobreakspace\textup{{\textup  {(i)}}\null }}, \lk{lemma.11.2.36}{Lemma\nobreakspace 11.2.36\null }).
Every nonzero point of the labelled fan therefore admits a basic chart after positive scaling into $\{\hat r<1\}$.
Applying \lk{lemma.11.3.13}{Lemma\nobreakspace 11.3.13\null } with $d=0$ and gauge $\hat r$ supplies a basic chart at $(0,0)$.
On $\{\lambda\tau<r\leq1\}$, $\RadRef_k(B_0,M_0)=\Col_r(B_0)$ (\lk{section*.1995}{Lemma\nobreakspace 15.2.27\null \nobreakspace\textup{{\textup  {(ii)}}\null }}) admits basic charts by \lk{lemma.15.1.30}{Lemma\nobreakspace 15.1.30\null }.
The compatible finite triangulation and the basic charts at every point give $\RadRef_k(B_0,M_0)\in\PLStrat$ by \lk{lemma.11.3.11}{Lemma\nobreakspace 11.3.11\null }.
The automorphism $\Upsilon$ of \lk{lemma.15.2.26}{Lemma\nobreakspace 15.2.26\null } carries $\RadRef_k(B_0,M_0)\times\Delta^p$ onto $\RadRef_k(B,M)$, so $\RadRef_k(B,M)\in\PLStrat$ (\lk{lemma.11.2.40}{Lemma\nobreakspace 11.2.40\null }, \lk{section*.1383}{Lemma\nobreakspace 13.3.3\null \nobreakspace\textup{{\textup  {(iii)}}\null }}).

\emph{Step~2: the initial vertex and row charts.}
At $T=0$, the region $\{r<\tau\}$ is empty, so \lk{section*.1995}{Lemma\nobreakspace 15.2.27\null \nobreakspace\textup{{\textup  {(ii)}}\null }} and \lk{section*.1953}{Lemma\nobreakspace 15.1.31\null \nobreakspace\textup{{\textup  {(iii)}}\null }} give $e_0^*\RadRef_k(B,M)=\operatorname{RAtom}(e_0^*B)$.
Over row~$0$, row charts therefore exist by~\lk{section*.1997}{\textup{{\textup  {(i)}}\null }}.
Over a positive row $\Row_m^k$ ($m\geq1$, $\tau>0$), \lk{section*.1949}{Lemma\nobreakspace 15.1.30\null \nobreakspace\textup{{\textup  {(iii)}}\null }} and \lk{section*.1455}{Theorem\nobreakspace 13.4.38\null \nobreakspace\textup{{\textup  {(f)}}\null }} supply row charts of $\Col_r(B)|_{U_2}$, and \lk{lemma.15.1.20}{Lemma\nobreakspace 15.1.20\null } ($k'=k-1$, $m'=m-1$, $J_0=\varnothing$, $h=\tau$, $Z=T_{\geq2}$) applied to $M^\circ$ supplies row charts of the first prescription on $\{r<\tau\}$.
By \lk{section*.1995}{Lemma\nobreakspace 15.2.27\null \nobreakspace\textup{{\textup  {(ii)}}\null }} and \lk{lemma.15.2.25}{Lemma\nobreakspace 15.2.25\null }, these are row charts of $\RadRef_k(B,M)$.
Hence $\RadRef_k(B,M)^\circ$ is flagged-stratified (\lk{corollary.13.4.44}{Corollary\nobreakspace 13.4.44\null }).

\emph{Step~3: the collar and the tail.}
Put $\rho=(1+\lambda)/2\in(\lambda,1)$.
For $r\geq\rho$ and $\tau\leq1$, we have $r\geq\rho>\lambda\geq\lambda\tau$.
Hence $\RadRef_k(B,M)=\Col_r(B)$ on $\{r\geq\rho\}$ (\lk{section*.1995}{Lemma\nobreakspace 15.2.27\null \nobreakspace\textup{{\textup  {(ii)}}\null }}), so $\RadRef_k(B,M)\in\Rad_{n,k,p}$ and $\partial\RadRef_k(B,M)=B$.
At $\tau=1$ and $r<1$, the sampled point of the first prescription is $(x,T_{\geq2},q)$ because $\samp_1(q)=q$, so $\RadRef_k(B,M)$ restricts to $M^\circ$.
At $\tau=1$ and $r=1$, it restricts to $\partial_{\mathrm{mk}}(d_0B)=\partial_{\mathrm{mk}}(\partial M)$ (\lk{section*.1625}{Lemma\nobreakspace 13.12.4\null \nobreakspace\textup{{\textup  {(ii)}}\null }}).
Hence $d_0\RadRef_k(B,M)=M$.

\emph{Step~4: external naturality.}
Let $\sigma\colon[p']\to[p]$ be an ordinal map, and put $\mathcal R=\abs{\sigma}^*\RadRef_k(B,M)$ and $\mathcal R'=\RadRef_k(\abs{\sigma}^*B,\abs{\sigma}^*M)$.
Both belong to $\Rad_{n,k,p'}$ (\lk{proposition.15.1.34}{Proposition\nobreakspace 15.1.34\null }), and the same $\lambda$ serves for $\abs{\sigma}^*M$ (\lk{section*.1953}{Lemma\nobreakspace 15.1.31\null \nobreakspace\textup{{\textup  {(iii)}}\null }}).
They agree on $\{r<\tau\}$ by \lk{section*.1259}{Lemma\nobreakspace 11.1.33\null \nobreakspace\textup{{\textup  {(ii)}}\null }} and on $\{\lambda\tau<r\leq1\}$ by \lk{section*.1953}{Lemma\nobreakspace 15.1.31\null \nobreakspace\textup{{\textup  {(iii)}}\null }}, where both restrictions are computed by \lk{section*.1995}{Lemma\nobreakspace 15.2.27\null \nobreakspace\textup{{\textup  {(ii)}}\null }}.
Since the pieces are connected and locally connected, $\mathcal R$ and $\mathcal R'$ agree on $\{\max\{r,\tau\}>0\}$ (\lk{lemma.13.3.5}{Lemma\nobreakspace 13.3.5\null }).
Both have the piece $\{0\}\times\{0\}\times\Delta^{p'}$, so $\mathcal R=\mathcal R'$.
\end{proof}

\begin{lemma}[Radial references are outer cones]
\label{lem:cmod-radial-reference-outer-cone}
Let $k\geq1$ and let $(B,M)\in(\ProfTail_{n,k})_0$ (\lk{notation.15.2.11}{Notation\nobreakspace 15.2.11\null }).
Then
\[
  \RadRef_k(B,M)\big|_{\mathring D^n\times\Delta^k}=\Cone_\Gamma\bigl(\partial_\Gamma(B,M)\bigr)
\]
(\lk{construction.15.2.4}{Construction\nobreakspace 15.2.4\null }, \lk{construction.15.2.22}{Construction\nobreakspace 15.2.22\null }).
\end{lemma}
\begin{proof}[prf:cmod-radial-reference-outer-cone]
\emph{Step~1: extension to a conical germ.}
Put $E=\RadRef_k(B,M)\in\Rad_{n,k,0}$ (\lk{section*.1998}{Proposition\nobreakspace 15.2.28\null \nobreakspace\textup{{\textup  {(ii)}}\null }}), let $r_E$ be a radial collar radius of $E$, and choose $r_E<a<1$.
For $c>0$, set $\Omega_c=\{(x,T)\in\R^n\times\DCone^{\mathrm{cum}}_k:r<c,\ \tau<c\}$.
Under the affine identification of \lk{lemma.13.4.4}{Lemma\nobreakspace 13.4.4\null }, $E|_{\Omega_1}$ is a coordinate-flag row germ (\lk{lemma.13.4.45}{Lemma\nobreakspace 13.4.45\null }, \lk{section*.1455}{Theorem\nobreakspace 13.4.38\null \nobreakspace\textup{{\textup  {(f)}}\null }}).
The linear automorphism $\mathrm{sc}_a(x,T)=(ax,aT)$ of $\R^n\times\DCone^{\mathrm{cum}}_k$ maps $\Omega_{1/a}$ onto $\Omega_1$, preserves every row $(\DCone^{\mathrm{cum}}_k)_j$, and satisfies $(\last_d x,T)\circ\mathrm{sc}_a=\theta_d\circ(\last_d x,T)$ for $\theta_d(z,T)=(az,aT)$.
By \lk{lemma.15.2.24}{Lemma\nobreakspace 15.2.24\null }, $\widetilde{\mathcal R}=\mathrm{sc}_a^*(E|_{\Omega_1})$ is a coordinate-flag row germ on $\Omega_{1/a}\supseteq D^n\times\Delta^k$ with stratum $\{(0,0)\}$.

For $v=(x,T)\in\mathring D^n\times\Delta^k$ and $\mu\in(0,1]$, the segment $\{tv:\mu\leq t\leq1\}$ lies in a single piece of $E$.
Indeed, it lies in a single row.
If $r<\tau$, it lies in $\{r<\tau\}$, and the sampled point $(x/\tau,T_{\geq2}/\tau)$ of the first prescription of \lk{construction.15.2.16}{Construction\nobreakspace 15.2.16\null } is the same at every $tv$.
If $r\geq\tau$ and $r>0$, it lies in $\{\lambda\tau<r<1\}$, and $\Phi_r(tv)=(x/r,\Trunc_r(T)/r)$ is the same at every $tv$.

Hence $S\cap\Omega_1$ is connected for every stratum $S$ of $E|_{\mathring D^n\times\Delta^k}$, because each of its points $v$ is joined in it to a point $av$ of the connected subset $aS$.
The strata of $\widetilde{\mathcal R}$ are therefore the sets $\mathrm{sc}_a^{-1}(S\cap\Omega_1)$.
They are stable under $v\mapsto\mu v$ for $\mu\in(0,1]$ and satisfy $\mathrm{sc}_a^{-1}(S\cap\Omega_1)\cap(\mathring D^n\times\Delta^k)=S$.

\emph{Step~2: the normal dimension bound at $\Gamma$.}
Let $\omega=(y,T)\in\Gamma$ satisfy $J=\{j\in\{1,\ldots,n\}:\abs{y_j}=1\}\neq\varnothing$.
The point $\mathrm{sc}_a(\omega)=(ay,aT)\in\Omega_1$ has radius $a>r_E$.
Since $E=\Col_r(B)$ on $\{r\geq r_E\}$, \lk{section*.1948}{Lemma\nobreakspace 15.1.30\null \nobreakspace\textup{{\textup  {(ii)}}\null }} shows that the stratum of $E$ through $\mathrm{sc}_a(\omega)$, and hence the stratum of $\widetilde{\mathcal R}$ through $\omega$, satisfies the normal dimension bound at $J_{\max}(ay)=J$ (\lk{notation.15.1.22}{Notation\nobreakspace 15.1.22\null }, \lk{definition.15.1.23}{Definition\nobreakspace 15.1.23\null }).

\emph{Step~3: application of \lk{lemma.15.2.10}{Lemma\nobreakspace 15.2.10\null }.}
Let $F=\mathring D^n_{J,\epsilon}\times\Delta^k$ for $(J,\epsilon)\in\mathcal F_n$.
On $F$, we have $r\circ\mathrm{sc}_a=a$ and $\Phi_r\circ\mathrm{sc}_a=\id$, so $\widetilde{\mathcal R}|_F=\Ang(B)|_F$ (\lk{construction.15.1.7}{Construction\nobreakspace 15.1.7\null }, \lk{section*.1381}{Lemma\nobreakspace 13.3.3\null \nobreakspace\textup{{\textup  {(i)}}\null }}).
At corner coordinate~$0$, the two local product formulas of \lk{section*.1621}{Lemma\nobreakspace 13.12.2\null \nobreakspace\textup{{\textup  {(ii)}}\null }} give $\Ang(B)|_F=\partial_{\mathrm{mk}}(B)|_F$.
With Step~1, the cube trace of $\widetilde{\mathcal R}$ (\lk{construction.15.2.9}{Construction\nobreakspace 15.2.9\null }) is therefore $E$.
By \lk{lemma.15.2.23}{Lemma\nobreakspace 15.2.23\null }, $\partial_\Gamma E=\partial_\Gamma(B,M)$.
Applying \lk{lemma.15.2.10}{Lemma\nobreakspace 15.2.10\null } at $o=0$, where $\operatorname{st}_0=\id$, yields $\RadRef_k(B,M)|_{\mathring D^n\times\Delta^k}=\Cone_\Gamma(\partial_\Gamma(B,M))$.
\end{proof}

\needspace{6\baselineskip}
\begin{lemma}[Constant width chains are valid for radial atoms]
\label{lem:cmod-atom-constant-width}
Let $p\geq0$, let $B\in\ProfOp_{n,0,p}$, and let $\delta'\in(0,1/16)$ be such that $8\delta'$ is a common collar width of $B$ (\lk{definition.13.8.14}{Definition\nobreakspace 13.8.14\null }, \lk{convention.15.1.6}{Convention\nobreakspace 15.1.6\null }).
Then the constant width chain $\varepsilon_0=\cdots=\varepsilon_p=\delta'/2$ is valid for $\operatorname{RAtom}(B)\in\Rad_{n,0,p}$ (\lk{definition.15.1.43}{Definition\nobreakspace 15.1.43\null }, \lk{section*.1997}{Proposition\nobreakspace 15.2.28\null \nobreakspace\textup{{\textup  {(i)}}\null }}), and the radius function $\check h_e$ of \lk{construction.15.1.45}{Construction\nobreakspace 15.1.45\null } is $\check h_{\delta'/2}(r)=\max\{r,\,1-2(1-\delta'/2-r)_+\}$ on $[1-2\delta',1]$.
\end{lemma}
\begin{proof}[prf:cmod-atom-constant-width]
Set $\varepsilon_0=\cdots=\varepsilon_p=\delta'/2\in(0,1/16)$.
Then $8\varepsilon_0=4\delta'<8\delta'$ is a common collar width of $B$.
The collar parameters of \lk{definition.15.1.43}{Definition\nobreakspace 15.1.43\null } are $\beta'=1-4\delta'$, $\beta=1-3\delta'$, and $r_0=1-2\delta'$, and $\operatorname{RAtom}(B)=\Col_r(B)$ on $\{r\geq r_0\}$ (\lk{construction.15.1.10}{Construction\nobreakspace 15.1.10\null }).
Hence the constant chain $\delta'/2$ is valid for $\operatorname{RAtom}(B)$.
In \lk{construction.15.1.45}{Construction\nobreakspace 15.1.45\null }, $e(q)=\delta'/2$ is constant, giving $\check h_e(r,q)=\max\{r,\,1-2(1-\delta'/2-r)_+\}=\check h_{\delta'/2}(r)$.
\end{proof}

\begin{definition}[Product-collar radial atoms]
\label{def:cmod-product-collar-atom}
In the setting of \lk{lemma.15.2.30}{Lemma\nobreakspace 15.2.30\null }, the \emph{product-collar radial atom} of $(B,\delta')$ is
\[
  \operatorname{RAtom}^{\mathrm{pc}}(B,\delta')
  =\operatorname{ch}_{\Rad\to\Norm}\bigl(\operatorname{RAtom}(B),\,\delta'/2\bigr)
\]
(\lk{construction.15.1.45}{Construction\nobreakspace 15.1.45\null }).
\end{definition}

\needspace{8\baselineskip}
\begin{lemma}[Product-collar radial atoms are atomic normal families with central vertex $\{0\}\times\Delta^p$]
\label{lem:cmod-normalized-atom}
Let $n\geq1$.
In the setting of \lk{lemma.15.2.30}{Lemma\nobreakspace 15.2.30\null } and \lk{definition.15.2.31}{Definition\nobreakspace 15.2.31\null }, $\operatorname{RAtom}^{\mathrm{pc}}(B,\delta')$ lies in $(\Cone^{\mathrm{nor}}_n)_p$ (\lk{definition.14.7.3}{Definition\nobreakspace 14.7.3\null }) with boundary $B$, admits simultaneous normal collars of width $\delta'/2$, agrees with $\operatorname{RAtom}(B)$ on $\{r\leq1-\delta'\}$, and has $\{0\}\times\Delta^p$ as its unique interior stratum of relative spatial dimension~$0$.
\end{lemma}
\begin{proof}[prf:cmod-normalized-atom]
Put $r_0=1-2\delta'$ and $\check h=\check h_{\delta'/2}$.
For every $r\in[r_0,1-\delta']$, we have $1-2(1-\delta'/2-r)=2r-1+\delta'\leq r$, so $\check h(r)=r$.
For every $r\in[1-\delta'/2,1]$, we have $(1-\delta'/2-r)_+=0$, so $\check h(r)=1$.
Hence the extended collar change $\overline\Theta_{\check h,r}$ equals $\id$ on $\{r\leq1-\delta'\}\cup\{r=1\}$ and is a face-preserving PL automorphism of $D^n\times\Delta^p$ over $\Delta^p$ (\lk{lemma.15.1.28}{Lemma\nobreakspace 15.1.28\null }).
By \lk{section*.1970}{Lemma\nobreakspace 15.1.47\null \nobreakspace\textup{{\textup  {(ii)}}\null }}, $\operatorname{RAtom}^{\mathrm{pc}}(B,\delta')=\overline\Theta_{\check h,r}(\operatorname{RAtom}(B))$ belongs to $\Norm_{n,0,p}$ with $\partial\operatorname{RAtom}^{\mathrm{pc}}(B,\delta')=B$.
By \lk{section*.1971}{Lemma\nobreakspace 15.1.47\null \nobreakspace\textup{{\textup  {(iii)}}\null }}, it agrees with $\operatorname{RAtom}(B)$ on $\{r\leq1-\delta'\}$ and with $\Col_1(B)$ on $\{r\geq1-\delta'/2\}$.
Hence it admits simultaneous normal collars of width $\delta'/2$ (\lk{section*.1936}{Lemma\nobreakspace 15.1.25\null \nobreakspace\textup{{\textup  {(i)}}\null }}).

Restricting $\overline\Theta_{\check h,r}$ to each vertex of $\Delta^p$ yields a face-preserving stratified PL isomorphism from the vertex fibre of $\operatorname{RAtom}(B)$ onto that of $\operatorname{RAtom}^{\mathrm{pc}}(B,\delta')$.
Since each vertex fibre of $\operatorname{RAtom}(B)$ is a face-marked abstract cone (\lk{section*.1997}{Proposition\nobreakspace 15.2.28\null \nobreakspace\textup{{\textup  {(i)}}\null }}), each vertex fibre of $\operatorname{RAtom}^{\mathrm{pc}}(B,\delta')$ is a face-marked abstract cone (\lk{proposition.15.1.42}{Proposition\nobreakspace 15.1.42\null }) and hence the normal model of a geometric atom (\lk{corollary.15.1.39}{Corollary\nobreakspace 15.1.39\null }).
Therefore $\operatorname{RAtom}^{\mathrm{pc}}(B,\delta')\in(\Cone^{\mathrm{nor}}_n)_p$.
On $\{1-\delta'<r<1\}$, every stratum of $\Col_{\check h}(B)$ has relative spatial dimension at least~$1$ (\lk{section*.1948}{Lemma\nobreakspace 15.1.30\null \nobreakspace\textup{{\textup  {(ii)}}\null }}).
On $\{r\leq1-\delta'\}$, $\operatorname{RAtom}^{\mathrm{pc}}(B,\delta')$ coincides with $\operatorname{RAtom}(B)$, whose unique interior stratum of relative spatial dimension~$0$ is $\{0\}\times\Delta^p$ (\lk{lemma.15.1.37}{Lemma\nobreakspace 15.1.37\null }).
Hence $\{0\}\times\Delta^p$ is the unique interior stratum of $\operatorname{RAtom}^{\mathrm{pc}}(B,\delta')$ of relative spatial dimension~$0$.
\end{proof}

\needspace{10\baselineskip}
\begin{theorem}[Atomic normal radial families are radial references]
\label{thm:cmod-annulus}
Let $k,p\geq0$, and let $E\in((\Rad_{n,k})_{\mathrm{atom}})_p$ be an atomic normal radial family of degree $k$ over $\Delta^p$ (\lk{notation.15.2.12}{Notation\nobreakspace 15.2.12\null }).
Then there exists a $\Gamma$-relative isomorphism (\lk{definition.15.2.13}{Definition\nobreakspace 15.2.13\null })
\[
  H\colon E\xrightarrow{\;\cong\;}\RadRef_k\bigl(\pi_k^{\mathrm{rad}}(E)\bigr).
\]
\end{theorem}
\begin{proof}[prf:cmod-annulus]
For $n=0$, both $E$ and $\RadRef_k(\pi_k^{\mathrm{rad}}(E))$ equal the unique element of $\Rad_{0,k,p}$ (\lk{definition.15.1.8}{Definition\nobreakspace 15.1.8\null }, \lk{proposition.15.2.28}{Proposition\nobreakspace 15.2.28\null }), and $H=\id$ has the required properties.
Let $n\geq1$.

\emph{Step~1: reduction to a point parameter.}
Put $E_*=E|_{e_0}\in((\Rad_{n,k})_{\mathrm{atom}})_0$ (\lk{proposition.15.1.34}{Proposition\nobreakspace 15.1.34\null }), and suppose $H_*\colon E_*\xrightarrow{\cong}\RadRef_k(\pi_k^{\mathrm{rad}}(E_*))$ is a $\Gamma$-relative isomorphism.
Let $J^E\colon E_*\times\Delta^p\xrightarrow{\cong}E$ be the face-preserving splitting of \lk{corollary.15.1.36}{Corollary\nobreakspace 15.1.36\null } normalized at $e_0$, with boundary restriction $b=J^E|_{\partial D^n\times\Delta^k\times\Delta^p}$ and (when $k\geq1$) tail restriction $m=J^E|_{D^n\times\{\tau=1\}\times\Delta^p}$.
If $k\geq1$, \lk{lemma.15.2.20}{Lemma\nobreakspace 15.2.20\null } (where $\sigma_0\colon[p]\to[0]$ is the unique ordinal map, so that $\RadRef_k(\pi_k^{\mathrm{rad}}(E_*))\times\Delta^p=\RadRef_k(\abs{\sigma_0}^*\partial E_*,\abs{\sigma_0}^*d_0E_*)$ by \lk{section*.1259}{Lemma\nobreakspace 11.1.33\null \nobreakspace\textup{{\textup  {(ii)}}\null }} and \lk{section*.1953}{Lemma\nobreakspace 15.1.31\null \nobreakspace\textup{{\textup  {(iii)}}\null }}) supplies a face-preserving PL automorphism $\Upsilon$ over $\DSt{k}\times\Delta^p$ carrying $\RadRef_k(\pi_k^{\mathrm{rad}}(E_*))\times\Delta^p$ onto $\RadRef_k(\pi_k^{\mathrm{rad}}(E))$ and restricting to $b$ on $\{r=1\}$ and to $m$ on $\{\tau=1\}$.
If $k=0$, \lk{lemma.15.2.21}{Lemma\nobreakspace 15.2.21\null } supplies a face-preserving PL automorphism $\Upsilon$ over $\Delta^p$ carrying $\operatorname{RAtom}(\partial E_*)\times\Delta^p$ onto $\operatorname{RAtom}(\partial E)$ and restricting to $b$ on $\{r=1\}$.
Then $H=\Upsilon\circ(H_*\times\id_{\Delta^p})\circ(J^E)^{-1}\colon E\xrightarrow{\cong}\RadRef_k(\pi_k^{\mathrm{rad}}(E))$ restricts to $b\,b^{-1}=\id$ on $\partial D^n\times\Delta^k\times\Delta^p$ and (when $k\geq1$) to $m\,m^{-1}=\id$ on $D^n\times\{\tau=1\}\times\Delta^p$, so $H$ is a $\Gamma$-relative isomorphism.
It therefore suffices to construct a $\Gamma$-relative isomorphism $H_*\colon E_*\xrightarrow{\cong}\RadRef_k(\pi_k^{\mathrm{rad}}(E_*))$.

\emph{Step~2: degree $k=0$ over a point.}
Assume $k=0$.
By \lk{definition.15.1.11}{Definition\nobreakspace 15.1.11\null }, there exists a face-preserving PL homeomorphism $\phi\colon\operatorname{RAtom}(\partial E_*)\xrightarrow{\cong}E_*$.
Put $b_\phi=\phi|_{\partial D^n}$ and form its radial extension $\Cone(b_\phi)$ (\lk{construction.15.1.40}{Construction\nobreakspace 15.1.40\null }, \lk{lemma.15.1.41}{Lemma\nobreakspace 15.1.41\null }).
Then $H_*=\Cone(b_\phi)\circ\phi^{-1}\colon E_*\xrightarrow{\cong}\operatorname{RAtom}(\partial E_*)$ is a $\Gamma$-relative isomorphism.

\emph{Step~3: unmarked continuation of a product-collar model for $k\geq1$.}
Assume now that $k\geq1$.
Let $r_{E_*}\in(0,1)$ be a radial collar radius of $E_*$, and let $\{o\}\subseteq\mathring D^n$ be the unique interior $0$-dimensional stratum of $e_0^*E_*$ (\lk{lemma.15.1.37}{Lemma\nobreakspace 15.1.37\null }).
Choose $0<\beta'<\beta<r_0<r_1<1$ such that $1-\beta'$ is a common collar width of $\partial E_*$ (\lk{lemma.13.8.15}{Lemma\nobreakspace 13.8.15\null }) and $r_0>\max\{r_{E_*},\norm{o}_\infty\}$, and form a product-collar model $E_*^{\mathrm{pc}}=\Theta^{E_*}(E_*)\in\Norm_{n,k,0}$ (\lk{construction.15.1.32}{Construction\nobreakspace 15.1.32\null }, \lk{lemma.15.1.33}{Lemma\nobreakspace 15.1.33\null }).
Here $\Theta^{E_*}\colon E_*\xrightarrow{\cong}E_*^{\mathrm{pc}}$ is a face-preserving stratified PL isomorphism over $\DSt{k}$ equal to $\id$ on $\{r\leq r_1\}\cup\{r=1\}$.
Hence $e_0^*E_*^{\mathrm{pc}}$ has the unique interior $0$-stratum $\{o\}$.
By \lk{definition.15.1.11}{Definition\nobreakspace 15.1.11\null }, a face-preserving PL homeomorphism carries $\operatorname{RAtom}(e_0^*\partial E_*)$ onto $e_0^*E_*^{\mathrm{pc}}$; the closed skeleta of $\operatorname{RAtom}(e_0^*\partial E_*)$ are cones from $0$ (\lk{lemma.15.1.38}{Lemma\nobreakspace 15.1.38\null }), hence connected.
Therefore the closed skeleta $Z_d=Z_d(e_0^*E_*^{\mathrm{pc}})$ satisfy $Z_0=\{o\}$ and every $Z_d$ ($0\leq d\leq n$) is connected.

Let $\delta_0\in(0,1)$ be a collar width of $E_*^{\mathrm{pc}}$ (\lk{definition.13.8.7}{Definition\nobreakspace 13.8.7\null }), and let $\mathcal U=(E_*^{\mathrm{pc}})^{\mathrm{unm}}$ be its unmarked continuation on $\Omega=(-1-\delta_0,1+\delta_0)^n\times\DSt{k}$ (\lk{construction.14.3.7}{Construction\nobreakspace 14.3.7\null }).
By \lk{proposition.13.5.3}{Proposition\nobreakspace 13.5.3\null }, \lk{section*.1477}{Lemma\nobreakspace 13.5.4\null \nobreakspace\textup{{\textup  {(ii)}}\null }}, and \lk{lemma.13.4.45}{Lemma\nobreakspace 13.4.45\null }, $\mathcal U$ is a coordinate-flag row germ on $\Omega$ (\lk{definition.13.4.5}{Definition\nobreakspace 13.4.5\null }).
By \lk{lemma.13.8.8}{Lemma\nobreakspace 13.8.8\null }, $\mathcal U$ coincides with $(E_*^{\mathrm{pc}})^\circ$ on $(-1,1)^n\times\DSt{k}$.
For every $(x,T)\in\partial D^n\times\DSt{k}$ with active face set $J=\{j\in\{1,\ldots,n\}:\abs{x_j}=1\}$ and sign vector $\epsilon=(\operatorname{sgn}(x_j))_{j\in J}$, $\mathcal U$ coincides near $(x,T)$ with the product $((E_*^{\mathrm{pc}})_J^\epsilon)^\circ\times(-\delta_0,\delta_0)^J$ in the collar coordinates of $J$, so the stratum of $\mathcal U$ through $(x,T)$ has relative spatial dimension $d\geq r_J+\abs{J}=n-\min J+1$ (\lk{section*.1542}{Proposition\nobreakspace 13.8.13\null \nobreakspace\textup{{\textup  {(ii)}}\null }}, \lk{definition.13.8.7}{Definition\nobreakspace 13.8.7\null }, \lk{notation.13.6.5}{Notation\nobreakspace 13.6.5\null }).
In particular, refining $\mathcal U|_{D^n\times\DSt{k}}$ by the open faces of $D^n$ recovers $E_*^{\mathrm{pc}}$, and $\mathcal U$ satisfies hypotheses \lk{section*.1773}{Hypothesis\nobreakspace 14.7.15\null \nobreakspace\textup{{\textup  {(1)}}\null }} and \lk{section*.1774}{Hypothesis\nobreakspace 14.7.15\null \nobreakspace\textup{{\textup  {(2)}}\null }} of \lk{hypothesis.14.7.15}{Hypothesis\nobreakspace 14.7.15\null }.

\emph{Step~4: compression into a vertex star via $\mathcal J\colon E_*\xrightarrow{\cong}F$.}
Choose a compatible finite geometric triangulation of $E_*^{\mathrm{pc}}$ on $D^n\times\Delta^k$ refining a linear triangulation of $D^n\times\Delta^k$ and having $(o,0)$ as a vertex (\lk{section*.1240}{Lemma\nobreakspace 11.1.13\null \nobreakspace\textup{{\textup  {(i)}}\null }}, \lk{proposition.A.11.8}{Proposition\nobreakspace A.11.8\null }).
Choose $\eta\in(0,\min\{r_1-\norm{o}_\infty,1\})$ such that the open convex neighbourhood
\[
  \mathcal N=\bigl\{(x,T)\in\R^n\times\Delta^k:\norm{x-o}_\infty<\eta,\ \tau<\eta\bigr\}
\]
lies in the open star of $(o,0)$ in this triangulation.
For every $\mu\in(0,1]$, both $\mathcal N$ and every open simplex in the open star of $(o,0)$ are stable under $v\mapsto(o,0)+\mu(v-(o,0))$; hence, for every stratum $S$ of $E_*^{\mathrm{pc}}|_{\mathcal N}$, $(o,0)+\mu(S-(o,0))\subseteq S$.
Applying \lk{lemma.14.7.16}{Lemma\nobreakspace 14.7.16\null } to $\mathcal U$ and $\mathcal N$ yields widths $1>a_1>\cdots>a_n>0$ and $\delta\in(0,1]$ such that the box $B_*=B_1^{o,a}(a_1)$ (\lk{notation.14.7.14}{Notation\nobreakspace 14.7.14\null }) satisfies $B_*\times\{T\in\Delta^k:\tau<\delta\}\subseteq\mathcal N$ (\lk{section*.1775}{Lemma\nobreakspace 14.7.16\null \nobreakspace\textup{{\textup  {(i)}}\null }}).
Choose scale constants $1=\lambda_0>\lambda_1>\cdots>\lambda_k>0$ with $\lambda_1<\min\{\delta,1/2\}$, with affine flag rescaling $e_\lambda\colon\DSt{k}\to\DSt{k}$ (\lk{definition.13.5.16}{Definition\nobreakspace 13.5.16\null }).
Then $B_*\times e_\lambda(\Delta^k)\subseteq\mathcal N$.

Applying \lk{corollary.13.10.2}{Corollary\nobreakspace 13.10.2\null } to $E_*^{\mathrm{pc}}\in\Norm_{n,k,0}$ with the weights $\lambda$ yields a face-preserving stratified PL isomorphism $\mathcal J^{\mathrm{pc}}\colon E_*^{\mathrm{pc}}\xrightarrow{\cong}e_\lambda^*E_*^{\mathrm{pc}}$ over $\DSt{k}$.
Applying \lk{proposition.14.7.17}{Proposition\nobreakspace 14.7.17\null } yields a face-preserving stratified PL isomorphism $\mathcal J_{\mathrm{box}}\colon E_*^{\mathrm{pc}}|_{D^n\times e_\lambda(\DSt{k})}\xrightarrow{\cong}E_*^{\mathrm{pc}}\|_{B_*\times e_\lambda(\DSt{k})}$ over $e_\lambda(\DSt{k})$.
For $a,v\in\R^n$, write $a\odot v=(a_1v_1,\ldots,a_nv_n)$.
Define the affine embedding $\sigma\colon\R^n\times\{T\in\DCone^{\mathrm{cum}}_k:\tau<2\}\to\R^n\times(\Delta^k\cap\{\tau<1\})$ by
\[
  \sigma(y,T)=\bigl(o+a\odot(y-o),\;(\lambda_1 T_1,\ldots,\lambda_k T_k)\bigr).
\]
Then $\sigma$ fixes $(o,0)$ and carries $D^n\times\Delta^k$ affinely onto $B_*\times e_\lambda(\Delta^k)$.
Let $F$ be the pullback of $\mathcal U$ along $\sigma|_{D^n\times\Delta^k}$, refined by the open faces of $D^n$ into rowwise connected components.
Then the composite
\[
  \mathcal J=\sigma^{-1}\circ\mathcal J_{\mathrm{box}}\circ(\id_{D^n}\times e_\lambda)\circ\mathcal J^{\mathrm{pc}}\circ\Theta^{E_*}\colon E_*\xrightarrow{\;\cong\;}F
\]
is a face-preserving stratified PL isomorphism over $\DSt{k}$.

\emph{Step~5: gauge straightening of $F|_{\mathring D^n\times\Delta^k}$ onto $\Cone_\Gamma(\partial_\Gamma F)$.}
Since $1>2\lambda_1>\cdots>2\lambda_k>0$, \lk{section*.1553}{Theorem\nobreakspace 13.9.1\null \nobreakspace\textup{{\textup  {(iv)}}\null }} and \lk{section*.1537}{Lemma\nobreakspace 13.8.10\null \nobreakspace\textup{{\textup  {(i)}}\null }} give $e_{2\lambda}^*E_*^{\mathrm{pc}}\in\Norm_{n,k,0}$ with collar width $\delta_0$.
By \lk{lemma.13.4.4}{Lemma\nobreakspace 13.4.4\null }, \lk{proposition.13.5.3}{Proposition\nobreakspace 13.5.3\null }, \lk{section*.1477}{Lemma\nobreakspace 13.5.4\null \nobreakspace\textup{{\textup  {(ii)}}\null }}, and \lk{lemma.13.4.45}{Lemma\nobreakspace 13.4.45\null }, the restriction $(e_{2\lambda}^*E_*^{\mathrm{pc}})^{\mathrm{unm}}|_{\{\tau<1\}}$ is a coordinate-flag row germ on $(-1-\delta_0,1+\delta_0)^n\times\{T\in\DCone^{\mathrm{cum}}_k:\tau<1\}$.
Put $U'=\sigma^{-1}(\mathcal N)\subseteq\R^n\times\{T\in\DCone^{\mathrm{cum}}_k:\tau<2\}$, an open neighbourhood of $D^n\times\Delta^k$ in $\R^n\times\DCone^{\mathrm{cum}}_k$.
On $U'$, we have $\sigma=(\id\times e_{2\lambda})\circ\theta$ for the global affine PL automorphism $\theta(y,T)=(o+a\odot(y-o),T/2)$ of $\R^n\times\DCone^{\mathrm{cum}}_k$, and by \lk{construction.14.3.7}{Construction\nobreakspace 14.3.7\null } and \lk{section*.1384}{Lemma\nobreakspace 13.3.3\null \nobreakspace\textup{{\textup  {(iv)}}\null }} we have $(\id\times e_{2\lambda})^*\mathcal U=(e_{2\lambda}^*E_*^{\mathrm{pc}})^{\mathrm{unm}}$ on $\{\tau<1\}$.
For every $0\leq d\leq n$ and every $0\leq j\leq k$, $\theta$ preserves the row $(\DCone^{\mathrm{cum}}_k)_j$ and commutes with $(\last_d y,T)$ via $\theta_d(z,T)=(\last_d o+(\last_d a)\odot(z-\last_d o),\,T/2)$.
By \lk{lemma.15.2.24}{Lemma\nobreakspace 15.2.24\null }, $\widetilde F=\sigma^*\mathcal U$ is a coordinate-flag row germ on $U'$.
Since $\sigma$ is affine fixing $(o,0)$ and $\mathcal U=E_*^{\mathrm{pc}}$ on $\mathcal N$, $\{(o,0)\}$ is a stratum of $\widetilde F$, and for every $\mu\in(0,1]$ and every stratum $S$ of $\widetilde F$, $(o,0)+\mu(S-(o,0))\subseteq S$.
For every $\omega=(y,T)\in\Gamma$ (\lk{notation.15.2.1}{Notation\nobreakspace 15.2.1\null }) with $J=\{j\in\{1,\ldots,n\}:\abs{y_j}=1\}\neq\varnothing$, setting $x=o+a\odot(y-o)$, the point $\sigma(\omega)=(x,e_\lambda(T))$ satisfies $x\in\partial B_*$, $J_1^{o,a}(a_1;x)=J$, and $(e_\lambda(T))_1=\lambda_1 T_1\leq\lambda_1<\delta$, so \lk{section*.1776}{Lemma\nobreakspace 14.7.16\null \nobreakspace\textup{{\textup  {(ii)}}\null }} shows that the stratum of $\mathcal U$ through $\sigma(\omega)$ satisfies the normal dimension bound at $J$ (\lk{definition.15.1.23}{Definition\nobreakspace 15.1.23\null }).
If this stratum has relative spatial dimension $d$, it is locally a PL graph over $(\last_d x,T)$ (\lk{lemma.13.2.17}{Lemma\nobreakspace 13.2.17\null }), and its preimage under $\sigma$ is locally a PL graph over $(\last_d y,T)$.
Hence the stratum of $\widetilde F$ through $\omega$ also has relative spatial dimension $d$ and satisfies the bound at $J$.

The cube trace of $\widetilde F$ is $F$ (\lk{construction.15.2.9}{Construction\nobreakspace 15.2.9\null }), so \lk{lemma.15.2.10}{Lemma\nobreakspace 15.2.10\null } yields $\operatorname{st}_o(F|_{\mathring D^n\times\Delta^k})=\Cone_\Gamma(\partial_\Gamma F)$.
By \lk{lemma.15.2.29}{Lemma\nobreakspace 15.2.29\null } and \lk{lemma.15.2.23}{Lemma\nobreakspace 15.2.23\null }, $\RadRef_k(\pi_k^{\mathrm{rad}}(E_*))|_{\mathring D^n\times\Delta^k}=\Cone_\Gamma(\partial_\Gamma(\partial E_*,d_0E_*))=\Cone_\Gamma(\partial_\Gamma E_*)$.
The face-preserving isomorphism $\mathcal J\colon E_*\xrightarrow{\cong}F$ over $\DSt{k}$ maps every outer face and every row onto itself, so $\mathcal J(\partial_\Gamma E_*)=\partial_\Gamma F$ (\lk{notation.15.2.8}{Notation\nobreakspace 15.2.8\null }).

\emph{Step~6: construction of $H_*$ fixing $\Gamma$.}
Define $\Upsilon_*=\Cone_{\hat r}(\mathcal J|_\Gamma)\colon D^n\times\Delta^k\to D^n\times\Delta^k$ as the radial extension of $\mathcal J|_\Gamma\colon\Gamma\xrightarrow{\cong}\Gamma$ with respect to the gauge $\hat r$ (\lk{construction.15.1.40}{Construction\nobreakspace 15.1.40\null }, \lk{notation.15.2.1}{Notation\nobreakspace 15.2.1\null }):
\[
  \Upsilon_*(x,T)=
  \left\{\begin{equations*}[l'l][t]
    \hat r(x,T)\,\mathcal J\bigl(x/\hat r(x,T),\;T/\hat r(x,T)\bigr), & (x,T)\neq(0,0),\\
    (0,0), & (x,T)=(0,0).
  \end{equations*}\right.
\]
Choose finite geometric triangulations of the source and the target $\Gamma$ that are compatible with the closures of the outer faces and for which $\mathcal J|_\Gamma$ is simplicial (\lk{proposition.A.11.8}{Proposition\nobreakspace A.11.8\null }, \lk{proposition.A.11.10}{Proposition\nobreakspace A.11.10\null }).
Each of their simplices lies in a hyperplane $\{x_i=\pm1\}$ or $\{\tau=1\}$, and each ray from $(0,0)$ meets $\Gamma$ at most once, so the cones from $(0,0)$ over the simplices triangulate $D^n\times\Delta^k$.
Since $\Upsilon_*$ is linear on each cone, it is a PL automorphism of $D^n\times\Delta^k$ with inverse $\Cone_{\hat r}((\mathcal J|_\Gamma)^{-1})$.
Because $\mathcal J$ is over $\Delta^k$, we have $\pr_{\Delta^k}\circ\Upsilon_*=\pr_{\Delta^k}$, $\hat r\circ\Upsilon_*=\hat r$, $\Upsilon_*|_\Gamma=\mathcal J|_\Gamma$, and, for every $\mu\in[0,1]$ and every $v\in D^n\times\Delta^k$, $\Upsilon_*(\mu v)=\mu\Upsilon_*(v)$.
On $\partial D^n\times\Delta^k\subseteq\Gamma$, $\Upsilon_*=\mathcal J$ preserves every signed open face of $\partial D^n$.
Since $\Upsilon_*$ is a bijection and carries the spatial boundary onto itself, it also carries $\mathring D^n\times\Delta^k$ onto itself.

Hence $\Upsilon_*$ fixes $(0,0)$ and preserves $\Gamma$, every outer face, every row, and piece dimensions, so it carries the relation generating $\Ang_\Gamma(\partial_\Gamma E_*)$ onto the one generating $\Ang_\Gamma(\partial_\Gamma F)$, where $\partial_\Gamma F=\mathcal J(\partial_\Gamma E_*)$ (\lk{construction.15.2.3}{Construction\nobreakspace 15.2.3\null }).
Since $\Upsilon_*$ also commutes with positive radial scaling, \lk{construction.15.2.4}{Construction\nobreakspace 15.2.4\null } gives $\Upsilon_*(\Cone_\Gamma(\partial_\Gamma E_*))=\Cone_\Gamma(\partial_\Gamma F)$.
On $\partial D^n\times\Delta^k$, we have $\operatorname{st}_o=\id$ and $\Upsilon_*=\mathcal J$ carries $\RadRef_k(\pi_k^{\mathrm{rad}}(E_*))|_{\partial D^n\times\Delta^k}=E_*|_{\partial D^n\times\Delta^k}$ onto $F|_{\partial D^n\times\Delta^k}$.
Hence $\Upsilon_*(\RadRef_k(\pi_k^{\mathrm{rad}}(E_*)))=\operatorname{st}_o(F)$, and the composite
\[
  H_*=\Upsilon_*^{-1}\circ\operatorname{st}_o\circ\mathcal J\colon E_*\xrightarrow{\;\cong\;}\RadRef_k\bigl(\pi_k^{\mathrm{rad}}(E_*)\bigr)
\]
is a $\Gamma$-relative isomorphism.
\end{proof}

In Steps~4--6 of \lk{theorem.15.2.33}{Theorem\nobreakspace 15.2.33\null }, compression places the inner box in the star of the cone point.
Over the flag cut, the spatial annulus is $D^n\setminus\mathring B_*$ (compare \cite[{Corollaries~3.18--3.19}]{RS72}).
The final correction is the radial extension $\Upsilon_*^{-1}=\Cone_{\hat r}((\mathcal J|_\Gamma)^{-1})$ (\lk{construction.15.1.40}{Construction\nobreakspace 15.1.40\null }).
The composite $H_*$ fixes $\Gamma$, and its shrinkings $\operatorname{Shr}_a(H_*)$ for $a\in[0,1]$ (\lk{construction.15.3.2}{Construction\nobreakspace 15.3.2\null }) form an Alexander isotopy relative to $\Gamma$ from $\id$ to $H_*$ (compare \cite[{Proposition~3.22(i)}]{RS72}).

\needspace{6\baselineskip}
\section{Cone transport and the Cone Classification}\label{sec:cmod-cone-classification}

For an atomic normal radial family $E$ and a PL map $a\colon\Delta^p\to[0,1]$, the cone transport $\operatorname{Transp}_a(E)$ (\lk{construction.15.3.8}{Construction\nobreakspace 15.3.8\null }) interpolates between $\operatorname{Transp}_0(E)=\RadRef_k(\pi_k^{\mathrm{rad}}(E))$ and $\operatorname{Transp}_1(E)=E$ (\lk{proposition.15.3.11}{Proposition\nobreakspace 15.3.11\null }).
The radial reference $\RadRef_k$ is a simplicial section of $\pi_k^{\mathrm{rad}}\colon(\Rad_{n,k})_{\mathrm{atom}}\to\ProfTail_{n,k}$.
Cone transport gives a simplicial homotopy over $\ProfTail_{n,k}$ from $\RadRef_k\circ\pi_k^{\mathrm{rad}}$ to $\id$ (\lk{proposition.15.3.13}{Proposition\nobreakspace 15.3.13\null }).
For $k=p=0$ and $a>0$, $\operatorname{Transp}_a(E)$ is the pullback of the radial reference along the Alexander shrinking (\cite[{Proposition~3.22(i)}]{RS72}) of a straightening $H$ of $E$ onto its radial reference, which equals $x\mapsto a\,H(x/a)$ on $\{r\leq a\}$ and $\id$ elsewhere.
With \lk{theorem.15.1.48}{Theorem\nobreakspace 15.1.48\null }, this yields the Cone Classification (\lk{theorem.15.3.18}{Theorem\nobreakspace 15.3.18\null }) and the cofreeness of $d_0$ (\lk{corollary.15.4.4}{Corollary\nobreakspace 15.4.4\null }).

\begin{notation}[Dilations]
\label{not:cmod-dilations}
Let $k,p\geq0$.
Using the truncated masses of \lk{notation.11.1.32}{Notation\nobreakspace 11.1.32\null } (\lk{section*.1262}{Lemma\nobreakspace 11.1.33\null \nobreakspace\textup{{\textup  {(v)}}\null }}), for every $h\in(0,1]$ and every $z=(x,T,q)\in D^n\times\Delta^k\times\Delta^p$ with $r\leq h$ and $\tau\leq h$ (\lk{convention.15.1.1}{Convention\nobreakspace 15.1.1\null }), the \emph{dilation} of $z$ at $h$ is
\[
  \delta_h(z)=\bigl(x/h,\;T/h,\;\samp_h(q)\bigr)\in D^n\times\Delta^k\times\Delta^p.
\]
For a function $f\colon D^n\times\Delta^k\times\Delta^p\to[0,1]$, write $\delta_f(z)=\delta_{f(z)}(z)$ at every $z=(x,T,q)$ with $f(z)>0$, $r\leq f(z)$, and $\tau\leq f(z)$.
\end{notation}

\begin{construction}[Shrinking blocks and shrinkings]
\label{con:cmod-shrinking-block}
Let $k,p\geq0$, let $a\colon\Delta^p\to[0,1]$ be PL, and let $H$ be a PL automorphism of $D^n\times\Delta^k\times\Delta^p$ over $\Delta^k\times\Delta^p$ with spatial component $H_{\mathrm{sp}}$.
The \emph{shrinking block} and its \emph{partial interior} are
\[
  \Omega_a=\{(x,T,q):\max\{r,\tau\}\leq a(q)\},
  \qquad
  \Omega_a^\circ=\{(x,T,q)\in\Omega_a:a(q)>0,\ r<a(q)\}
\]
(\lk{convention.15.1.1}{Convention\nobreakspace 15.1.1\null }).
The \emph{shrinking} of $H$ is the map $\operatorname{Shr}_a(H)(z)=(\operatorname{Shr}_a(H)_{\mathrm{sp}}(z),T,q)$ on $D^n\times\Delta^k\times\Delta^p$, where, with the dilation $\delta_a$ of \lk{notation.15.3.1}{Notation\nobreakspace 15.3.1\null },
\[
  \operatorname{Shr}_a(H)_{\mathrm{sp}}(z)=
  \left\{\begin{equations*}[l'l][t]
    a(q)\,H_{\mathrm{sp}}\bigl(\delta_a(z)\bigr), & z=(x,T,q)\in\Omega_a,\ a(q)>0,\\
    x, & \text{otherwise.}
  \end{equations*}\right.
\]
\end{construction}

\begin{definition}[Admissible straightenings]
\label{def:cmod-admissible-straightening}
For $k,p\geq0$ and an atomic normal radial family $E\in((\Rad_{n,k})_{\mathrm{atom}})_p$ (\lk{notation.15.2.12}{Notation\nobreakspace 15.2.12\null }), write
\[
  \RadRef(E)=\RadRef_k\bigl(\pi_k^{\mathrm{rad}}(E)\bigr)
\]
(\lk{construction.15.2.16}{Construction\nobreakspace 15.2.16\null }).
An \emph{admissible straightening} of $E$ is a $\Gamma$-relative isomorphism $H\colon E\xrightarrow{\cong}\RadRef(E)$ (\lk{definition.15.2.13}{Definition\nobreakspace 15.2.13\null }).
\end{definition}

\begin{lemma}[Radial references are self-similar stratum by stratum]
\label{lem:cmod-reference-self-similarity}
Let $k,p\geq0$, let $b_0\in(\ProfTail_{n,k})_p$ (\lk{notation.15.2.11}{Notation\nobreakspace 15.2.11\null }), and set $\mathcal R=\RadRef_k(b_0)$ (\lk{construction.15.2.16}{Construction\nobreakspace 15.2.16\null }).
For every $h\in(0,1]$ and every $z=(x,T,q)\in D^n\times\Delta^k\times\Delta^p$ with $r<h$ and $\tau\leq h$, the points $z$ and $\delta_h(z)$ lie in the same stratum of $\mathcal R$ (\lk{notation.15.3.1}{Notation\nobreakspace 15.3.1\null }).
\end{lemma}
\begin{proof}[prf:cmod-reference-self-similarity]
Write $b_0=(B,M)$ when $k\geq1$ and $b_0=B$ when $k=0$ (\lk{construction.15.2.16}{Construction\nobreakspace 15.2.16\null }, \lk{construction.15.1.10}{Construction\nobreakspace 15.1.10\null }).
For every $s\in[h,1]$, we have $r<h\leq s$ and $\tau\leq h\leq s$, so $\delta_s(z)=(x/s,T/s,\samp_s(q))$ is defined.
Because $\Trunc_s(q)$ is continuous in $s$ (\lk{notation.11.1.32}{Notation\nobreakspace 11.1.32\null }), the path $s\mapsto\delta_s(z)$ on $[h,1]$ is continuous.
Since $\samp_1(q)=q$, it joins $\delta_1(z)=z$ to $\delta_h(z)$.
Dividing cumulative coordinates by $s>0$ preserves the set $\{i:T_i>0\}$, so the path lies in a single row of $\DSt{k}$ (\lk{convention.13.4.3}{Convention\nobreakspace 13.4.3\null }).
For $s\in[h,1]$ and $0<b\leq s$, \lk{section*.1258}{Lemma\nobreakspace 11.1.33\null \nobreakspace\textup{{\textup  {(i)}}\null }} gives the identity
\[
  \samp_{b/s}\bigl(\samp_s(q)\bigr)=\frac{s\,\Trunc_{b/s}(\samp_s(q))}{b}=\frac{\Trunc_b(q)}{b}=\samp_b(q),
\]
and for every $1\leq i\leq k$, $(\Trunc_{b/s}(T/s))_i=\min(T_i,b)/s=(\Trunc_b(T))_i/s$ (\lk{notation.11.1.32}{Notation\nobreakspace 11.1.32\null }).
We consider three cases.
\begin{enumerate}[label=\textup{(\alph*)}]
  \item Suppose $r=\tau=0$.
  Then $x=0$ and $T=0$, so for every $s\in[h,1]$, $\delta_s(z)=(0,0,\samp_s(q))$ lies in the central stratum $\{0\}\times\{0\}\times\Delta^p$ of $\mathcal R$ (\lk{section*.1982}{Construction\nobreakspace 15.2.16\null \nobreakspace\textup{{\textup  {(3)}}\null }}, \lk{construction.15.1.10}{Construction\nobreakspace 15.1.10\null }).
  \item Suppose $r<\tau$.
  Then $\tau>0$, so $k\geq1$.
  For every $s\in[h,1]$, $\delta_s(z)$ satisfies $r/s<\tau/s\leq1$, so it lies in $\{r<\tau\}$.
  Under the interior sampling map of \lk{section*.1980}{Construction\nobreakspace 15.2.16\null \nobreakspace\textup{{\textup  {(1)}}\null }}, taking $b=\tau\leq s$ yields the equality
  \[
    \Bigl(\frac{x/s}{\tau/s},\;\frac{T_{\geq2}/s}{\tau/s},\;\samp_{\tau/s}\bigl(\samp_s(q)\bigr)\Bigr)
    =\Bigl(\frac{x}{\tau},\;\frac{T_{\geq2}}{\tau},\;\samp_\tau(q)\Bigr),
  \]
  which does not depend on $s$.
  Hence the connected path lies in one row and in the preimage of one stratum of $M$.
  It therefore lies in one piece of $\mathcal R|_{\{r<\tau\}}$, and hence in one stratum of $\mathcal R$.
  \item Suppose $r\geq\tau$ and $r>0$.
  For every $s\in[h,1]$, we have $0<r/s<1$ and $\tau/s\leq r/s$.
  When $k\geq1$, choose $\lambda\in(r_M,1)$ as in \lk{construction.15.2.16}{Construction\nobreakspace 15.2.16\null }; then $\lambda(\tau/s)<r/s<1$, so $\delta_s(z)$ lies in the region $\{\lambda\tau<r<1,\ r>0\}$ of \lk{section*.1981}{Construction\nobreakspace 15.2.16\null \nobreakspace\textup{{\textup  {(2)}}\null }}.
  When $k=0$, $\delta_s(z)$ lies in $\{0<r<1\}$ (\lk{construction.15.1.10}{Construction\nobreakspace 15.1.10\null }).
  On this region $\mathcal R$ equals $\Col_r(B)$, and taking $b=r\leq s$ shows that, for every $s\in[h,1]$, the sampling map $\Phi_r$ of \lk{construction.15.1.5}{Construction\nobreakspace 15.1.5\null } satisfies the equality
  \[
    \Phi_r\bigl(\delta_s(z)\bigr)
    =\Bigl(\frac{x/s}{r/s},\;\frac{\Trunc_{r/s}(T/s)}{r/s},\;\samp_{r/s}\bigl(\samp_s(q)\bigr)\Bigr)
    =\Bigl(\frac{x}{r},\;\frac{\Trunc_r(T)}{r},\;\samp_r(q)\Bigr).
  \]
  Hence the connected path lies in one row and in the preimage of one stratum of $\Ang(B)$, so in one piece of $\Col_r(B)$ on this region, and therefore in one stratum of $\mathcal R$.
\end{enumerate}
Hence in every case $z$ and $\delta_h(z)$ lie in the same stratum of $\mathcal R$.
\end{proof}

\begin{lemma}[Relative automorphisms of a radial reference fix every stratum]
\label{lem:cmod-reference-rigidity}
Let $k,p\geq0$, let $b\in(\ProfTail_{n,k})_p$ (\lk{notation.15.2.11}{Notation\nobreakspace 15.2.11\null }), and set $\mathcal R=\RadRef_k(b)$ (\lk{construction.15.2.16}{Construction\nobreakspace 15.2.16\null }).
Let $U\colon\mathcal R\xrightarrow{\cong}\mathcal R$ be a $\Gamma$-relative isomorphism (\lk{definition.15.2.13}{Definition\nobreakspace 15.2.13\null }).
Then, for every stratum $S$ of $\mathcal R$, one has $U(S)=S$.
\end{lemma}
\begin{proof}[prf:cmod-reference-rigidity]
By \lk{proposition.15.2.28}{Proposition\nobreakspace 15.2.28\null }\lk{section*.1997}{\textup{{\textup  {(i)}}\null }}--\lk{section*.1998}{\textup{{\textup  {(ii)}}\null }}, $\mathcal R\in\Rad_{n,k,p}$ and $e_0^*\mathcal R=\operatorname{RAtom}(e_0^*\partial\mathcal R)\in(\Cone^{\mathrm{rad}}_n)_p$.
Let $\rho\in(0,1)$ be a radial collar radius of $\mathcal R$ (\lk{definition.15.1.8}{Definition\nobreakspace 15.1.8\null }).
Let $S$ be a stratum of $\mathcal R$.
If $S\subseteq\partial D^n\times\Delta^k\times\Delta^p$, then $U$ fixes $S$ pointwise because $\partial D^n\times\Delta^k\times\Delta^p\subseteq\Gamma\times\Delta^p$, so $U(S)=S$.
The central stratum $O=\{0\}\times\{0\}\times\Delta^p$ is the unique stratum of $e_0^*\mathcal R$ in $\mathring D^n\times\{0\}\times\Delta^p$ of relative spatial dimension~$0$ (\lk{lemma.15.1.37}{Lemma\nobreakspace 15.1.37\null }).
Because $U$ preserves the initial row, the interior $\mathring D^n\times\Delta^k\times\Delta^p$, and dimensions of strata, it preserves relative spatial dimensions (\lk{definition.13.2.13}{Definition\nobreakspace 13.2.13\null }), so $U(O)=O$.

Suppose now that $S\not\subseteq\partial D^n\times\Delta^k\times\Delta^p$ and $S\neq O$.
Then $S\subseteq\mathring D^n\times\Delta^k\times\Delta^p$ (\lk{definition.15.1.8}{Definition\nobreakspace 15.1.8\null }).
Choose $z=(x,T,q)\in S$.
Then $r<1$, and $(r,\tau)\neq(0,0)$ because every point with $r=\tau=0$ lies in $O$ (\lk{convention.13.4.3}{Convention\nobreakspace 13.4.3\null }).
\begin{enumerate}[label=\textup{(\alph*)}]
  \item Suppose $r<\tau$.
  Then $\tau>0$, so $k\geq1$, and \lk{lemma.15.3.4}{Lemma\nobreakspace 15.3.4\null } with $h=\tau$ gives $\delta_\tau(z)\in S$.
  Because $\delta_\tau(z)\in D^n\times\{\tau=1\}\times\Delta^p\subseteq\Gamma\times\Delta^p$, we have $U(\delta_\tau(z))=\delta_\tau(z)\in S\cap U(S)$, so $U(S)=S$.
  \item Suppose $r\geq\tau$.
  Then $r>0$.
  Since $r<1$ and $\rho<1$, we have $r<\min\{1,r/\rho\}$; choose $h\in(r,\min\{1,r/\rho\})$.
  Then $\tau\leq r<h\leq1$, so \lk{lemma.15.3.4}{Lemma\nobreakspace 15.3.4\null } gives $\delta_h(z)\in S$.
  The spatial radius of $\delta_h(z)$ is $r/h\in(\rho,1)$, so $\delta_h(z)$ lies in $\Theta_r^{-1}(L\times(\rho,1))$ for a unique $L\in\Ang(\partial\mathcal R)$ (\lk{lemma.15.2.14}{Lemma\nobreakspace 15.2.14\null }).
  Hence $S=S_{\mathcal R}(L)$, and \lk{lemma.15.2.15}{Lemma\nobreakspace 15.2.15\null } applied to $U$ gives $U(S)=S$.
\end{enumerate}
In every case, $U(S)=S$.
\end{proof}

\begin{lemma}[Shrinking calculus for straightenings]
\label{lem:cmod-shrinking-calculus}
Let $k,p\geq0$, let $a\colon\Delta^p\to[0,1]$ be PL, and let $H,H_1,H_2$ be PL automorphisms of $D^n\times\Delta^k\times\Delta^p$ over $\Delta^k\times\Delta^p$ that map every closed face of $D^n$ onto itself and equal $\id$ on $\Gamma\times\Delta^p$ (\lk{notation.15.2.1}{Notation\nobreakspace 15.2.1\null }, \lk{construction.15.3.2}{Construction\nobreakspace 15.3.2\null }).
\begin{enumerate}[label=\textup{(\roman*)}]
  \item\ilb{item:cmod-shrinking-calculus-automorphism}
    $\operatorname{Shr}_a(H)$ is a PL automorphism of $D^n\times\Delta^k\times\Delta^p$ over $\Delta^k\times\Delta^p$ with inverse $\operatorname{Shr}_a(H^{-1})$.
    It maps every closed face of $D^n$ onto itself and equals $\id$ on $\Gamma\times\Delta^p$, on $\{\tau=a(q)\}$, and outside $\Omega_a^\circ$.
  \item\ilb{item:cmod-shrinking-calculus-dilation}
    One has $\operatorname{Shr}_a(H)(\Omega_a^\circ)=\Omega_a^\circ$, and $\delta_a\circ\operatorname{Shr}_a(H)=H\circ\delta_a$ on $\Omega_a^\circ$ (\lk{notation.15.3.1}{Notation\nobreakspace 15.3.1\null }).
  \item\ilb{item:cmod-shrinking-calculus-multiplicative}
    One has $\operatorname{Shr}_a(H_2\circ H_1)=\operatorname{Shr}_a(H_2)\circ\operatorname{Shr}_a(H_1)$.
  \item\ilb{item:cmod-shrinking-calculus-reference}
    For every $b\in(\ProfTail_{n,k})_p$ (\lk{notation.15.2.11}{Notation\nobreakspace 15.2.11\null }), if $H$ is a $\Gamma$-relative automorphism of $\mathcal R=\RadRef_k(b)$ (\lk{definition.15.2.13}{Definition\nobreakspace 15.2.13\null }), then for every stratum $S$ of $\mathcal R$, one has $\operatorname{Shr}_a(H)(S)=S$, and in particular $\operatorname{Shr}_a(H)^*\mathcal R=\mathcal R$.
\end{enumerate}
\end{lemma}
\begin{proof}[prf:cmod-shrinking-calculus]
\emph{Assertion~\lk{section*.2006}{\textup{{\textup  {(i)}}\null }}.}
By \lk{construction.15.3.2}{Construction\nobreakspace 15.3.2\null }, $\operatorname{Shr}_a(H)$ equals $\id$ outside $\Omega_a\cap\{a>0\}$.
Let $z=(x,T,q)\in\Omega_a\cap\{a>0\}$ with $\max\{r,\tau\}=a(q)$.
If $r=a(q)$, then $\delta_a(z)\in\partial D^n\times\Delta^k\times\Delta^p\subseteq\Gamma\times\Delta^p$.
If $k\geq1$ and $\tau=a(q)$, then $\delta_a(z)\in D^n\times\{\tau=1\}\times\Delta^p\subseteq\Gamma\times\Delta^p$.
In both cases $H(\delta_a(z))=\delta_a(z)$ and $H^{-1}(\delta_a(z))=\delta_a(z)$, so $\operatorname{Shr}_a(H)(z)=(a(q)\cdot x/a(q),T,q)=z$ and likewise $\operatorname{Shr}_a(H^{-1})(z)=z$.
At points with $\max\{r,\tau\}=a(q)=0$, both maps are the identity by definition.
Put $\widehat B=\{(T,q)\in\Delta^k\times\Delta^p:\tau\leq a(q)\}$.
Applying \lk{lemma.15.1.16}{Lemma\nobreakspace 15.1.16\null }\lk{section*.1925}{\textup{{\textup  {(i)}}\null }}--\lk{section*.1926}{\textup{{\textup  {(ii)}}\null }} over $\widehat B$ to $H$ with $h(T,q)=a(q)$, $\omega(T,q)=T$, $(T,q)\mapsto q$, and $X=Y=D^n\times\Delta^k\times\Delta^p$ yields mutually inverse PL automorphisms $\operatorname{Shr}_a(H)$ and $\operatorname{Shr}_a(H^{-1})$ of the scaled carrier $\Omega_a$.
Both equal $\id$ on $\{\max\{r,\tau\}=a(q)\}$, so compact gluing (\lk{proposition.A.11.2}{Proposition\nobreakspace A.11.2\null }) with $\id$ on the closed subpolyhedron $\{\max\{r,\tau\}\geq a(q)\}$ shows that $\operatorname{Shr}_a(H)$ is a PL automorphism of $D^n\times\Delta^k\times\Delta^p$ over $\Delta^k\times\Delta^p$ with inverse $\operatorname{Shr}_a(H^{-1})$.
When $k=0$, every point of $\{\tau=a(q)\}=\{a(q)=0\}$ already lies outside $\Omega_a\cap\{a>0\}$.
Hence $\operatorname{Shr}_a(H)$ equals $\id$ outside $\Omega_a^\circ$ and on $\{\tau=a(q)\}$.
Every point $(x,T,q)\in\partial D^n\times\Delta^k\times\Delta^p$ satisfies $r=1\geq a(q)$, so it lies outside $\Omega_a^\circ$.
When $k\geq1$, every point $(x,T,q)\in D^n\times\{\tau=1\}\times\Delta^p$ satisfies either $a(q)<1=\tau$, in which case it lies outside $\Omega_a^\circ$, or $a(q)=1=\tau$, in which case it lies in $\{\tau=a(q)\}$.
Hence $\operatorname{Shr}_a(H)|_{\Gamma\times\Delta^p}=\id_{\Gamma\times\Delta^p}$.
Because $\operatorname{Shr}_a(H)$ is a bijection over $\Delta^k\times\Delta^p$ fixing $\partial D^n\times\Delta^k\times\Delta^p$ pointwise, it fixes every proper closed face of $D^n$ pointwise and maps $D^n\times\Delta^k\times\Delta^p$ onto itself, so it maps every closed face of $D^n$ onto itself.

\emph{Assertion~\lk{section*.2007}{\textup{{\textup  {(ii)}}\null }}.}
Let $z=(x,T,q)\in\Omega_a^\circ$.
Then $\operatorname{Shr}_a(H)(z)=(a(q)\,H_{\mathrm{sp}}(\delta_a(z)),T,q)$ (\lk{construction.15.3.2}{Construction\nobreakspace 15.3.2\null }).
Because $r<a(q)$, $\delta_a(z)\in\mathring D^n\times\Delta^k\times\Delta^p$.
Since $H$ is a bijection over $\Delta^k\times\Delta^p$ fixing $\partial D^n\times\Delta^k\times\Delta^p$ pointwise, $H_{\mathrm{sp}}(\delta_a(z))\in\mathring D^n$.
Hence $\operatorname{Shr}_a(H)(z)$ has spatial norm less than $a(q)$ and the same $(T,q)$, so $\operatorname{Shr}_a(H)(z)\in\Omega_a^\circ$.
Because $H$ is over $\Delta^k\times\Delta^p$, we obtain the identity
\[
  \delta_a\bigl(\operatorname{Shr}_a(H)(z)\bigr)
  =\bigl(H_{\mathrm{sp}}(\delta_a(z)),\;T/a(q),\;\samp_{a(q)}(q)\bigr)
  =H\bigl(\delta_a(z)\bigr).
\]
Applying the inclusion $\operatorname{Shr}_a(H)(\Omega_a^\circ)\subseteq\Omega_a^\circ$ to $H^{-1}$ gives $\operatorname{Shr}_a(H)^{-1}(\Omega_a^\circ)=\operatorname{Shr}_a(H^{-1})(\Omega_a^\circ)\subseteq\Omega_a^\circ$ by~\lk{section*.2006}{\textup{{\textup  {(i)}}\null }}, so $\operatorname{Shr}_a(H)(\Omega_a^\circ)=\Omega_a^\circ$.

\emph{Assertion~\lk{section*.2008}{\textup{{\textup  {(iii)}}\null }}.}
The composite $H_2\circ H_1$ satisfies the same hypotheses as $H$.
Outside $\Omega_a^\circ$, both $\operatorname{Shr}_a(H_2\circ H_1)$ and $\operatorname{Shr}_a(H_2)\circ\operatorname{Shr}_a(H_1)$ equal $\id$ by~\lk{section*.2006}{\textup{{\textup  {(i)}}\null }}.
For every $z=(x,T,q)\in\Omega_a^\circ$, \lk{section*.2007}{\textup{{\textup  {(ii)}}\null }} gives $\operatorname{Shr}_a(H_1)(z)\in\Omega_a^\circ$ and
\[
  \delta_a\bigl(\operatorname{Shr}_a(H_2)(\operatorname{Shr}_a(H_1)(z))\bigr)
  =H_2\bigl(H_1(\delta_a(z))\bigr)
  =\delta_a\bigl(\operatorname{Shr}_a(H_2\circ H_1)(z)\bigr).
\]
Both $\operatorname{Shr}_a(H_2)(\operatorname{Shr}_a(H_1)(z))$ and $\operatorname{Shr}_a(H_2\circ H_1)(z)$ have the same $(T,q)$ with $a(q)>0$, and $x'\mapsto x'/a(q)$ is injective, so they are equal.

\emph{Assertion~\lk{section*.2009}{\textup{{\textup  {(iv)}}\null }}.}
By \lk{lemma.15.3.5}{Lemma\nobreakspace 15.3.5\null }, every stratum of $\mathcal R$ is mapped onto itself by $H$.
Let $S$ be a stratum of $\mathcal R$ and let $z=(x,T,q)\in S$.
If $z\notin\Omega_a^\circ$, then $\operatorname{Shr}_a(H)(z)=z\in S$ by~\lk{section*.2006}{\textup{{\textup  {(i)}}\null }}.
Suppose $z\in\Omega_a^\circ$.
By \lk{lemma.15.3.4}{Lemma\nobreakspace 15.3.4\null } with $h=a(q)$, $\delta_a(z)\in S$, and hence $H(\delta_a(z))\in S$.
By~\lk{section*.2007}{\textup{{\textup  {(ii)}}\null }}, $w=\operatorname{Shr}_a(H)(z)$ lies in $\Omega_a^\circ$ and satisfies $\delta_a(w)=H(\delta_a(z))\in S$.
Applying \lk{lemma.15.3.4}{Lemma\nobreakspace 15.3.4\null } with $h=a(q)$ to $w$ shows that $w\in S$.
Hence $\operatorname{Shr}_a(H)(S)\subseteq S$.
Applying the same inclusion to $H^{-1}$ gives $\operatorname{Shr}_a(H)^{-1}(S)=\operatorname{Shr}_a(H^{-1})(S)\subseteq S$ by~\lk{section*.2006}{\textup{{\textup  {(i)}}\null }}, so $\operatorname{Shr}_a(H)(S)=S$.
Because $\operatorname{Shr}_a(H)$ is a PL homeomorphism and $\mathcal R\in\PLStrat$ (\lk{proposition.15.2.28}{Proposition\nobreakspace 15.2.28\null }\lk{section*.1997}{\textup{{\textup  {(i)}}\null }}--\lk{section*.1998}{\textup{{\textup  {(ii)}}\null }}, \lk{section*.1383}{Lemma\nobreakspace 13.3.3\null \nobreakspace\textup{{\textup  {(iii)}}\null }}), $\operatorname{Shr}_a(H)^*\mathcal R=\{\operatorname{Shr}_a(H)^{-1}(S):S\in\mathcal R\}=\mathcal R$.
\end{proof}

\begin{lemma}[Cone transport does not depend on the straightening]
\label{lem:cmod-cone-transport-well-defined}
Let $k,p\geq0$, let $E\in((\Rad_{n,k})_{\mathrm{atom}})_p$, and let $a\colon\Delta^p\to[0,1]$ be PL.
For every pair of admissible straightenings $H,H'$ of $E$ (\lk{definition.15.3.3}{Definition\nobreakspace 15.3.3\null }), one has
\[
  \operatorname{Shr}_a(H')^*\RadRef(E)=\operatorname{Shr}_a(H)^*\RadRef(E)
\]
(\lk{construction.15.3.2}{Construction\nobreakspace 15.3.2\null }, \lk{definition.13.2.9}{Definition\nobreakspace 13.2.9\null }).
\end{lemma}
\begin{proof}[prf:cmod-cone-transport-well-defined]
Set $U=H'\circ H^{-1}$.
Then $U$ is a $\Gamma$-relative automorphism of $\RadRef(E)$ (\lk{definition.15.2.13}{Definition\nobreakspace 15.2.13\null }).
By \lk{section*.2008}{Lemma\nobreakspace 15.3.6\null \nobreakspace\textup{{\textup  {(iii)}}\null }}, $\operatorname{Shr}_a(H')=\operatorname{Shr}_a(U)\circ\operatorname{Shr}_a(H)$.
By \lk{section*.2009}{Lemma\nobreakspace 15.3.6\null \nobreakspace\textup{{\textup  {(iv)}}\null }} and \lk{section*.2006}{Lemma\nobreakspace 15.3.6\null \nobreakspace\textup{{\textup  {(i)}}\null }}, for every stratum $S$ of $\RadRef(E)$, one has $\operatorname{Shr}_a(U)^{-1}(S)=S$ and hence
\[
  \operatorname{Shr}_a(H')^{-1}(S)
  =\operatorname{Shr}_a(H)^{-1}\bigl(\operatorname{Shr}_a(U)^{-1}(S)\bigr)
  =\operatorname{Shr}_a(H)^{-1}(S).
\]
Because $\operatorname{Shr}_a(H)$ and $\operatorname{Shr}_a(H')$ are PL homeomorphisms and $\RadRef(E)\in\PLStrat$ (\lk{section*.2006}{Lemma\nobreakspace 15.3.6\null \nobreakspace\textup{{\textup  {(i)}}\null }}, \lk{proposition.15.2.28}{Proposition\nobreakspace 15.2.28\null }\lk{section*.1997}{\textup{{\textup  {(i)}}\null }}--\lk{section*.1998}{\textup{{\textup  {(ii)}}\null }}, \lk{section*.1383}{Lemma\nobreakspace 13.3.3\null \nobreakspace\textup{{\textup  {(iii)}}\null }}), it follows that $\operatorname{Shr}_a(H')^*\RadRef(E)=\operatorname{Shr}_a(H)^*\RadRef(E)$.
\end{proof}

\begin{construction}[Cone transport]
\label{con:cmod-cone-transport}
Let $k$, $p$, $E$, and $a$ be as in \lk{lemma.15.3.7}{Lemma\nobreakspace 15.3.7\null }.
The \emph{cone transport} of $E$ at $a$ is the partition $\operatorname{Transp}_a(E)=\operatorname{Shr}_a(H)^*\RadRef(E)$ of $D^n\times\Delta^k\times\Delta^p$ for an admissible straightening $H$ of $E$, which exists by \lk{theorem.15.2.33}{Theorem\nobreakspace 15.2.33\null }; by \lk{lemma.15.3.7}{Lemma\nobreakspace 15.3.7\null }, it does not depend on $H$.
\end{construction}

\begin{notation}[Local regions for cone transport]
\label{not:cmod-transport-regions}
For $k,p\geq0$, a PL map $a\colon\Delta^p\to[0,1]$, and $\rho\in(0,1)$, define $v_a(T,q)=\max\{\tau,a(q)\}$ (\lk{convention.15.1.1}{Convention\nobreakspace 15.1.1\null }) and put
\[
  U_{\mathrm{in}}(a)=\{v_a>0,\ r<v_a\},
  \qquad
  U_{\mathrm{out}}(a,\rho)=\{r>\rho v_a\},
  \qquad
  Z(a)=\{r=\tau=a(q)=0\}
\]
in $D^n\times\Delta^k\times\Delta^p$.
\end{notation}

\begin{lemma}[Local formulas for cone transport]
\label{lem:cmod-cone-transport-local}
Let $k,p\geq0$, let $E\in((\Rad_{n,k})_{\mathrm{atom}})_p$, let $a\colon\Delta^p\to[0,1]$ be PL, let $H$ be an admissible straightening of $E$ (\lk{definition.15.3.3}{Definition\nobreakspace 15.3.3\null }), and let $\rho\in(0,1)$ be a common radial collar radius of $E$ and $\RadRef(E)$.
Keep $v_a$, $U_{\mathrm{in}}(a)$, $U_{\mathrm{out}}(a,\rho)$, and $Z(a)$ of \lk{notation.15.3.9}{Notation\nobreakspace 15.3.9\null }.
\begin{enumerate}[label=\textup{(\roman*)}]
  \item\ilb{item:cmod-cone-transport-local-cover}
    The sets $U_{\mathrm{in}}(a)\subseteq\mathring D^n\times\Delta^k\times\Delta^p$ and $U_{\mathrm{out}}(a,\rho)$ are open in $D^n\times\Delta^k\times\Delta^p$, and $D^n\times\Delta^k\times\Delta^p=U_{\mathrm{in}}(a)\cup U_{\mathrm{out}}(a,\rho)\cup Z(a)$.
  \item\ilb{item:cmod-cone-transport-local-inner}
    For every $z\in U_{\mathrm{in}}(a)$, the piece of $\operatorname{Transp}_a(E)$ containing $z$ is $\operatorname{Shr}_a(H)^{-1}(H(S))$, where $S$ is the stratum of $E$ containing $\delta_{v_a}(z)$.
    Consequently, for every subset $U\subseteq U_{\mathrm{in}}(a)$, one has $\operatorname{Transp}_a(E)|_U=(\delta_{v_a}|_U)^*E$ (\lk{definition.13.2.9}{Definition\nobreakspace 13.2.9\null }).
  \item\ilb{item:cmod-cone-transport-local-outer}
    For every $z\in U_{\mathrm{out}}(a,\rho)$, the points $\operatorname{Shr}_a(H)(z)$ and $z$ lie in the same stratum of $\RadRef(E)$.
    Consequently, for every stratum $S$ of $\RadRef(E)$, $\operatorname{Shr}_a(H)^{-1}(S)\cap U_{\mathrm{out}}(a,\rho)=S\cap U_{\mathrm{out}}(a,\rho)$, and for every subset $U\subseteq U_{\mathrm{out}}(a,\rho)$, one has $\operatorname{Transp}_a(E)|_U=\RadRef(E)|_U$.
  \item\ilb{item:cmod-cone-transport-local-central}
    One has $Z(a)\subseteq\mathring D^n\times\{0\}\times\Delta^p$, $\operatorname{Shr}_a(H)|_{Z(a)}=\id_{Z(a)}$, and $Z(a)\subseteq\operatorname{Shr}_a(H)^{-1}(\{0\}\times\{0\}\times\Delta^p)$.
\end{enumerate}
\end{lemma}
\begin{proof}[prf:cmod-cone-transport-local]
\emph{Assertion~\lk{section*.2012}{\textup{{\textup  {(i)}}\null }}.}
The functions $r$ and $v_a$ are continuous, so $U_{\mathrm{in}}(a)$ and $U_{\mathrm{out}}(a,\rho)$ are open.
On $U_{\mathrm{in}}(a)$, we have $r<v_a\leq1$, so $U_{\mathrm{in}}(a)\subseteq\mathring D^n\times\Delta^k\times\Delta^p$.
Let $z=(x,T,q)\in(D^n\times\Delta^k\times\Delta^p)\setminus Z(a)$.
If $v_a(T,q)>0$ and $r<v_a(T,q)$, then $z\in U_{\mathrm{in}}(a)$.
If $v_a(T,q)>0$ and $r\geq v_a(T,q)$, then $r>\rho v_a(T,q)$ because $\rho<1$, so $z\in U_{\mathrm{out}}(a,\rho)$.
If $v_a(T,q)=0$, then $\tau=a(q)=0$; since $z\notin Z(a)$, we have $r>0=\rho v_a(T,q)$, so $z\in U_{\mathrm{out}}(a,\rho)$.
Hence $D^n\times\Delta^k\times\Delta^p=U_{\mathrm{in}}(a)\cup U_{\mathrm{out}}(a,\rho)\cup Z(a)$.

\emph{Assertion~\lk{section*.2013}{\textup{{\textup  {(ii)}}\null }}.}
Let $z=(x,T,q)\in U_{\mathrm{in}}(a)$, and let $S$ be the stratum of $E$ containing $\delta_{v_a}(z)$.
It suffices to show that $\operatorname{Shr}_a(H)(z)\in H(S)$.
\begin{enumerate}[label=\textup{(\alph*)}]
  \item Suppose $a(q)\geq\tau$.
  Then $v_a(T,q)=a(q)>0$ and $z\in\Omega_a^\circ$, with $\delta_{v_a}(z)=\delta_a(z)$.
  By \lk{section*.2007}{Lemma\nobreakspace 15.3.6\null \nobreakspace\textup{{\textup  {(ii)}}\null }}, $w=\operatorname{Shr}_a(H)(z)$ lies in $\Omega_a^\circ$ and satisfies $\delta_a(w)=H(\delta_a(z))\in H(S)$.
  By \lk{lemma.15.3.4}{Lemma\nobreakspace 15.3.4\null } for $\RadRef(E)$ with $h=a(q)$, $w\in H(S)$.
  \item Suppose $\tau\geq a(q)$.
  Then $v_a(T,q)=\tau>0$, so $k\geq1$, and $z$ lies outside $\Omega_a^\circ$ if $\tau>a(q)$ and in $\{\tau=a(q)\}$ if $\tau=a(q)$.
  By \lk{section*.2006}{Lemma\nobreakspace 15.3.6\null \nobreakspace\textup{{\textup  {(i)}}\null }}, $\operatorname{Shr}_a(H)(z)=z$.
  By \lk{lemma.15.3.4}{Lemma\nobreakspace 15.3.4\null } for $\RadRef(E)$ with $h=\tau$, $z$ lies in the stratum of $\RadRef(E)$ containing $\delta_\tau(z)=\delta_{v_a}(z)$.
  Because $\delta_\tau(z)\in D^n\times\{\tau=1\}\times\Delta^p\subseteq\Gamma\times\Delta^p$, we have $H(\delta_\tau(z))=\delta_\tau(z)\in S$, so $\delta_\tau(z)\in H(S)$.
  Hence $\operatorname{Shr}_a(H)(z)=z\in H(S)$.
\end{enumerate}
Now let $U\subseteq U_{\mathrm{in}}(a)$.
Because $H$ and $\operatorname{Shr}_a(H)$ are PL homeomorphisms and $\RadRef(E)\in\PLStrat$ (\lk{proposition.15.2.28}{Proposition\nobreakspace 15.2.28\null }\lk{section*.1997}{\textup{{\textup  {(i)}}\null }}--\lk{section*.1998}{\textup{{\textup  {(ii)}}\null }}, \lk{section*.1383}{Lemma\nobreakspace 13.3.3\null \nobreakspace\textup{{\textup  {(iii)}}\null }}), the pieces of $\operatorname{Transp}_a(E)$ are the sets $\operatorname{Shr}_a(H)^{-1}(H(S))$ as $S$ runs over $E$.
For every stratum $S$ of $E$, we have $\operatorname{Shr}_a(H)^{-1}(H(S))\cap U=(\delta_{v_a}|_U)^{-1}(S)$.
Taking connected components of the nonempty intersections gives $\operatorname{Transp}_a(E)|_U=(\delta_{v_a}|_U)^*E$.

\emph{Assertion~\lk{section*.2014}{\textup{{\textup  {(iii)}}\null }}.}
Let $z=(x,T,q)\in U_{\mathrm{out}}(a,\rho)$.
If $z\notin\Omega_a^\circ$, then $\operatorname{Shr}_a(H)(z)=z$ by \lk{section*.2006}{Lemma\nobreakspace 15.3.6\null \nobreakspace\textup{{\textup  {(i)}}\null }}.
Suppose $z\in\Omega_a^\circ$.
Then $a(q)>0$, $r<a(q)$, and $\tau\leq a(q)$, so $v_a(T,q)=a(q)$ and $\rho a(q)<r<a(q)$.
The point $\delta_a(z)$ has spatial radius $r/a(q)\in(\rho,1)$, so it lies in $\Theta_r^{-1}(L\times(\rho,1))$ for a unique $L\in\Ang(\partial E)$ (\lk{lemma.15.2.14}{Lemma\nobreakspace 15.2.14\null }).
By \lk{proposition.15.2.28}{Proposition\nobreakspace 15.2.28\null }\lk{section*.1997}{\textup{{\textup  {(i)}}\null }}--\lk{section*.1998}{\textup{{\textup  {(ii)}}\null }}, $\partial\RadRef(E)=\partial E$.
Then $\delta_a(z)\in S_E(L)$, so \lk{lemma.15.2.15}{Lemma\nobreakspace 15.2.15\null } applied to the boundary-relative isomorphism $H$ gives $H(\delta_a(z))\in H(S_E(L))=S_{\RadRef(E)}(L)$.
By \lk{section*.2007}{Lemma\nobreakspace 15.3.6\null \nobreakspace\textup{{\textup  {(ii)}}\null }}, $w=\operatorname{Shr}_a(H)(z)$ lies in $\Omega_a^\circ$ and satisfies $\delta_a(w)=H(\delta_a(z))\in S_{\RadRef(E)}(L)$.
Applying \lk{lemma.15.3.4}{Lemma\nobreakspace 15.3.4\null } to $\RadRef(E)$ with $h=a(q)$ at both $z$ and $w$ gives $z\in S_{\RadRef(E)}(L)$ and $w\in S_{\RadRef(E)}(L)$.
Since $z\in U_{\mathrm{out}}(a,\rho)$ was arbitrary, for every stratum $S$ of $\RadRef(E)$ we have $\operatorname{Shr}_a(H)^{-1}(S)\cap U_{\mathrm{out}}(a,\rho)=S\cap U_{\mathrm{out}}(a,\rho)$.
For every subset $U\subseteq U_{\mathrm{out}}(a,\rho)$, intersecting with $U$ and taking connected components yields $\operatorname{Transp}_a(E)|_U=\RadRef(E)|_U$.

\emph{Assertion~\lk{section*.2015}{\textup{{\textup  {(iv)}}\null }}.}
Every $z=(x,T,q)\in Z(a)$ satisfies $r=0$, $\tau=0$, and $a(q)=0$, hence $x=0$ and $T=0$ (\lk{convention.13.4.3}{Convention\nobreakspace 13.4.3\null }), so $Z(a)\subseteq\mathring D^n\times\{0\}\times\Delta^p$.
Because $a(q)=0$, $z\notin\Omega_a^\circ$, so $\operatorname{Shr}_a(H)(z)=z$ by \lk{section*.2006}{Lemma\nobreakspace 15.3.6\null \nobreakspace\textup{{\textup  {(i)}}\null }}.
Since $z=(0,0,q)$ lies in the central stratum $\{0\}\times\{0\}\times\Delta^p$ of $\RadRef(E)$ (\lk{section*.1982}{Construction\nobreakspace 15.2.16\null \nobreakspace\textup{{\textup  {(3)}}\null }}, \lk{construction.15.1.10}{Construction\nobreakspace 15.1.10\null }), we obtain $z\in\operatorname{Shr}_a(H)^{-1}(\{0\}\times\{0\}\times\Delta^p)$.
\end{proof}

\begin{proposition}[Cone transport interpolates from the radial reference to the family]
\label{prop:cmod-cone-transport-identities}
Let $k,p\geq0$, let $E\in((\Rad_{n,k})_{\mathrm{atom}})_p$, and let $a\colon\Delta^p\to[0,1]$ be PL.
\begin{enumerate}[label=\textup{(\roman*)}]
  \item\ilb{item:cmod-cone-transport-identities-endpoints}
    One has $\operatorname{Transp}_0(E)=\RadRef_k(\pi_k^{\mathrm{rad}}(E))$ and $\operatorname{Transp}_1(E)=E$ (\lk{construction.15.3.8}{Construction\nobreakspace 15.3.8\null }).
  \item\ilb{item:cmod-cone-transport-identities-profile}
    For every common radial collar radius $\rho\in(0,1)$ of $E$ and $\RadRef(E)$ and every $\rho'\in(\rho,1)$, one has $\operatorname{Transp}_a(E)|_{\{r\geq\rho'\}}=\Col_r(\partial E)|_{\{r\geq\rho'\}}$.
    When $k\geq1$, one has $d_0\operatorname{Transp}_a(E)=d_0E$.
  \item\ilb{item:cmod-cone-transport-identities-stationary}
    For every $b\in(\ProfTail_{n,k})_p$, one has $\operatorname{Transp}_a(\RadRef_k(b))=\RadRef_k(b)$.
  \item\ilb{item:cmod-cone-transport-identities-natural}
    For every $p'\geq0$ and every ordinal map $\sigma\colon[p']\to[p]$, one has $\abs{\sigma}^*\operatorname{Transp}_a(E)=\operatorname{Transp}_{a\circ\abs{\sigma}}(\abs{\sigma}^*E)$.
\end{enumerate}
\end{proposition}
\begin{proof}[prf:cmod-cone-transport-identities]
Let $H$ be an admissible straightening of $E$ (\lk{definition.15.3.3}{Definition\nobreakspace 15.3.3\null }, \lk{theorem.15.2.33}{Theorem\nobreakspace 15.2.33\null }).

\emph{Assertion~\lk{section*.2017}{\textup{{\textup  {(i)}}\null }}.}
When $a\equiv0$, $\Omega_a\cap\{a>0\}=\varnothing$, so $\operatorname{Shr}_0(H)=\id$ (\lk{construction.15.3.2}{Construction\nobreakspace 15.3.2\null }) and $\operatorname{Transp}_0(E)=\RadRef(E)=\RadRef_k(\pi_k^{\mathrm{rad}}(E))$.
When $a\equiv1$, we have $\Omega_a=D^n\times\Delta^k\times\Delta^p$ and, for every $q\in\Delta^p$, $\samp_1(q)=q$ (\lk{notation.11.1.32}{Notation\nobreakspace 11.1.32\null }), so $\operatorname{Shr}_1(H)=H$.
Because $H$ maps the strata of $E$ bijectively onto those of $\RadRef(E)$, $\operatorname{Transp}_1(E)=H^*\RadRef(E)=E$.

\emph{Assertion~\lk{section*.2018}{\textup{{\textup  {(ii)}}\null }}.}
Let $\rho\in(0,1)$ be a common radial collar radius of $E$ and $\RadRef(E)$, and let $\rho'\in(\rho,1)$.
Every point $(x,T,q)$ with $r\geq\rho'$ satisfies $\rho v_a(T,q)\leq\rho<\rho'\leq r$, so $\{r\geq\rho'\}\subseteq U_{\mathrm{out}}(a,\rho)$ (\lk{notation.15.3.9}{Notation\nobreakspace 15.3.9\null }).
Applying \lk{section*.2014}{Lemma\nobreakspace 15.3.10\null \nobreakspace\textup{{\textup  {(iii)}}\null }} to $U=\{r\geq\rho'\}$ gives the equalities
\[
  \operatorname{Transp}_a(E)\big|_{\{r\geq\rho'\}}=\RadRef(E)\big|_{\{r\geq\rho'\}}=\Col_r(\partial E)\big|_{\{r\geq\rho'\}},
\]
because $\partial\RadRef(E)=\partial E$ (\lk{proposition.15.2.28}{Proposition\nobreakspace 15.2.28\null }\lk{section*.1997}{\textup{{\textup  {(i)}}\null }}--\lk{section*.1998}{\textup{{\textup  {(ii)}}\null }}) and $\rho'$ is a radial collar radius of $\RadRef(E)$ (\lk{lemma.15.1.9}{Lemma\nobreakspace 15.1.9\null }).
Suppose now that $k\geq1$, and let $\delta^0\colon[k-1]\to[k]$ be the $0$th coface map, with $\iota_0=\abs{\delta^0}\times\id_{\Delta^p}\colon\DSt{k-1}\times\Delta^p\to\DSt{k}\times\Delta^p$.
Because $\operatorname{Shr}_a(H)$ is a PL automorphism over $\Delta^k\times\Delta^p$ (\lk{section*.2006}{Lemma\nobreakspace 15.3.6\null \nobreakspace\textup{{\textup  {(i)}}\null }}) and $\RadRef(E)$ refines the rows of $\DSt{k}\times\Delta^p$, the partition $\operatorname{Transp}_a(E)$ refines the rows as well, so the base change $d_0\operatorname{Transp}_a(E)=\iota_0^*\operatorname{Transp}_a(E)$ is defined (\lk{definition.13.3.2}{Definition\nobreakspace 13.3.2\null }).
The image of $\id_{D^n}\times\iota_0$ is $D^n\times\{\tau=1\}\times\Delta^p$, which $\operatorname{Shr}_a(H)$ fixes pointwise (\lk{section*.2006}{Lemma\nobreakspace 15.3.6\null \nobreakspace\textup{{\textup  {(i)}}\null }}).
Hence, for every stratum $S$ of $\RadRef(E)$,
\[
  (\id_{D^n}\times\iota_0)^{-1}\bigl(\operatorname{Shr}_a(H)^{-1}(S)\bigr)=(\id_{D^n}\times\iota_0)^{-1}(S).
\]
Taking connected components over each row of $\DSt{k-1}\times\Delta^p$ yields $d_0\operatorname{Transp}_a(E)=d_0\RadRef(E)=d_0E$ (\lk{section*.1998}{Proposition\nobreakspace 15.2.28\null \nobreakspace\textup{{\textup  {(ii)}}\null }}).

\emph{Assertion~\lk{section*.2019}{\textup{{\textup  {(iii)}}\null }}.}
Let $b\in(\ProfTail_{n,k})_p$, and put $E_b=\RadRef_k(b)$.
By \lk{proposition.15.2.28}{Proposition\nobreakspace 15.2.28\null }\lk{section*.1997}{\textup{{\textup  {(i)}}\null }}--\lk{section*.1998}{\textup{{\textup  {(ii)}}\null }}, $E_b\in((\Rad_{n,k})_{\mathrm{atom}})_p$ and $\pi_k^{\mathrm{rad}}(E_b)=b$, so $\RadRef(E_b)=E_b$ and $\id$ is an admissible straightening of $E_b$.
Since $\operatorname{Shr}_a(\id)=\id$ (\lk{construction.15.3.2}{Construction\nobreakspace 15.3.2\null }), \lk{lemma.15.3.7}{Lemma\nobreakspace 15.3.7\null } gives $\operatorname{Transp}_a(E_b)=\operatorname{Shr}_a(\id)^*E_b=E_b$.

\emph{Assertion~\lk{section*.2020}{\textup{{\textup  {(iv)}}\null }}.}
Let $p'\geq0$ and let $\sigma\colon[p']\to[p]$ be an ordinal map.
By \lk{proposition.15.1.34}{Proposition\nobreakspace 15.1.34\null } and \lk{section*.1384}{Lemma\nobreakspace 13.3.3\null \nobreakspace\textup{{\textup  {(iv)}}\null }}, $\abs{\sigma}^*E\in\Rad_{n,k,p'}$ and $e_0^*(\abs{\sigma}^*E)=\abs{\sigma}^*(e_0^*E)$.
Every vertex fibre of $\abs{\sigma}^*(e_0^*E)$ is a vertex fibre of $e_0^*E$ and hence a face-marked abstract cone (\lk{definition.15.1.35}{Definition\nobreakspace 15.1.35\null }), so $\abs{\sigma}^*E\in((\Rad_{n,k})_{\mathrm{atom}})_{p'}$ (\lk{notation.15.2.12}{Notation\nobreakspace 15.2.12\null }).
Put $a'=a\circ\abs{\sigma}\colon\Delta^{p'}\to[0,1]$, and define
\begin{equations*}[rL]
  \iota_\sigma&\colon D^n\times\Delta^k\times\Delta^{p'}\longrightarrow D^n\times\Delta^k\times\Delta^p,
  \qquad \iota_\sigma(x,T,q')=(x,T,\abs{\sigma}q'),\\
  \widehat H&\colon D^n\times\Delta^k\times\Delta^{p'}\longrightarrow D^n\times\Delta^k\times\Delta^{p'},
  \qquad \widehat H(x,T,q')=\bigl(H_{\mathrm{sp}}(x,T,\abs{\sigma}q'),\,T,\,q'\bigr),
\end{equations*}
so that $\iota_\sigma\circ\widehat H=H\circ\iota_\sigma$.
Then $\widehat H$ is a PL automorphism with inverse formed in the same way from $H^{-1}$, maps every closed face of $D^n$ onto itself, and equals $\id$ on $\Gamma\times\Delta^{p'}$.
For every stratum $S$ of $E$, $\iota_\sigma\circ\widehat H=H\circ\iota_\sigma$ gives $\widehat H(\iota_\sigma^{-1}(S))=\iota_\sigma^{-1}(H(S))$, and since $\widehat H$ is a homeomorphism over $\Delta^k\times\Delta^{p'}$, it maps the connected components of $\iota_\sigma^{-1}(S)$ bijectively onto those of $\iota_\sigma^{-1}(H(S))$.
Because every stratum of $E$ and of $\RadRef(E)$ lies in a single row, $\widehat H$ is a $\Gamma$-relative isomorphism $\abs{\sigma}^*E\xrightarrow{\cong}\abs{\sigma}^*\RadRef(E)$ (\lk{definition.13.2.9}{Definition\nobreakspace 13.2.9\null }).
By \lk{proposition.15.1.34}{Proposition\nobreakspace 15.1.34\null }, \lk{section*.1384}{Lemma\nobreakspace 13.3.3\null \nobreakspace\textup{{\textup  {(iv)}}\null }}, and \lk{proposition.15.2.28}{Proposition\nobreakspace 15.2.28\null }\lk{section*.1997}{\textup{{\textup  {(i)}}\null }}--\lk{section*.1998}{\textup{{\textup  {(ii)}}\null }}, $\abs{\sigma}^*\RadRef(E)=\RadRef_k(\pi_k^{\mathrm{rad}}(\abs{\sigma}^*E))=\RadRef(\abs{\sigma}^*E)$.
Hence $\widehat H$ is an admissible straightening of $\abs{\sigma}^*E$.

Let $(x,T,q')\in D^n\times\Delta^k\times\Delta^{p'}$.
Then $(x,T,q')\in\Omega_{a'}\cap\{a'>0\}$ if and only if $\iota_\sigma(x,T,q')\in\Omega_a\cap\{a>0\}$.
If $(x,T,q')\in\Omega_{a'}\cap\{a'>0\}$, then \lk{section*.1259}{Lemma\nobreakspace 11.1.33\null \nobreakspace\textup{{\textup  {(ii)}}\null }} gives $\abs{\sigma}(\samp_{a'(q')}(q'))=\samp_{a'(q')}(\abs{\sigma}q')$, and therefore
\begin{equations*}[rL]
  \iota_\sigma\bigl(\operatorname{Shr}_{a'}(\widehat H)(x,T,q')\bigr)
  &=\Bigl(a'(q')\,H_{\mathrm{sp}}\bigl(x/a'(q'),\,T/a'(q'),\,\samp_{a'(q')}(\abs{\sigma}q')\bigr),\,T,\,\abs{\sigma}q'\Bigr)\\
  &=\operatorname{Shr}_a(H)\bigl(\iota_\sigma(x,T,q')\bigr).
\end{equations*}
If $(x,T,q')\notin\Omega_{a'}\cap\{a'>0\}$, then both $\operatorname{Shr}_{a'}(\widehat H)$ and $\operatorname{Shr}_a(H)$ are the identity at these points (\lk{construction.15.3.2}{Construction\nobreakspace 15.3.2\null }), so both sides equal $\iota_\sigma(x,T,q')$.
Hence $\iota_\sigma\circ\operatorname{Shr}_{a'}(\widehat H)=\operatorname{Shr}_a(H)\circ\iota_\sigma$.
For every stratum $S$ of $\RadRef(E)$, the pieces of $\abs{\sigma}^*\operatorname{Transp}_a(E)$ contained in $\iota_\sigma^{-1}(\operatorname{Shr}_a(H)^{-1}(S))$ are the connected components of that set, which lies in a single row.
Since $\iota_\sigma^{-1}(\operatorname{Shr}_a(H)^{-1}(S))=\operatorname{Shr}_{a'}(\widehat H)^{-1}(\iota_\sigma^{-1}(S))$ and $\operatorname{Shr}_{a'}(\widehat H)$ is a homeomorphism over $\Delta^k\times\Delta^{p'}$, these connected components are the preimages under $\operatorname{Shr}_{a'}(\widehat H)$ of the connected components of $\iota_\sigma^{-1}(S)$.
Therefore $\abs{\sigma}^*\operatorname{Transp}_a(E)=\operatorname{Shr}_{a'}(\widehat H)^*(\abs{\sigma}^*\RadRef(E))=\operatorname{Transp}_{a'}(\abs{\sigma}^*E)$ by \lk{lemma.15.3.7}{Lemma\nobreakspace 15.3.7\null }.
\end{proof}

\begin{lemma}[Cone transports are atomic normal radial families with the same boundary and tail]
\label{lem:cmod-cone-transport-atomic}
Let $k,p\geq0$, let $E\in((\Rad_{n,k})_{\mathrm{atom}})_p$, and let $a\colon\Delta^p\to[0,1]$ be PL.
Then $\operatorname{Transp}_a(E)\in((\Rad_{n,k})_{\mathrm{atom}})_p$ and $\pi_k^{\mathrm{rad}}(\operatorname{Transp}_a(E))=\pi_k^{\mathrm{rad}}(E)$; in particular, $\partial\operatorname{Transp}_a(E)=\partial E$.
Moreover, for every admissible straightening $H$ of $E$ (\lk{definition.15.3.3}{Definition\nobreakspace 15.3.3\null }),
\[
  \operatorname{Shr}_a(H)\colon\operatorname{Transp}_a(E)\xrightarrow{\;\cong\;}\RadRef(E)
\]
is a $\Gamma$-relative isomorphism equal to $\id$ outside $\Omega_a$.
\end{lemma}
\begin{proof}[prf:cmod-cone-transport-atomic]
Let $H$ be an admissible straightening of $E$ (\lk{theorem.15.2.33}{Theorem\nobreakspace 15.2.33\null }), and write $B=\partial E$.
By \lk{proposition.15.2.28}{Proposition\nobreakspace 15.2.28\null }\lk{section*.1997}{\textup{{\textup  {(i)}}\null }}--\lk{section*.1998}{\textup{{\textup  {(ii)}}\null }}, $\RadRef(E)\in\Rad_{n,k,p}$ with $\partial\RadRef(E)=B$ and $e_0^*\RadRef(E)=\operatorname{RAtom}(e_0^*B)\in(\Cone^{\mathrm{rad}}_n)_p$.
Let $r_E$ and $r_{\RadRef}$ be radial collar radii of $E$ and $\RadRef(E)$, and set $\rho=\max\{r_E,r_{\RadRef}\}\in(0,1)$; by \lk{lemma.15.1.9}{Lemma\nobreakspace 15.1.9\null }, $\rho$ is a common radial collar radius of $E$ and $\RadRef(E)$.
Keep $v_a$, $U_{\mathrm{in}}(a)$, $U_{\mathrm{out}}(a,\rho)$, and $Z(a)$ of \lk{notation.15.3.9}{Notation\nobreakspace 15.3.9\null }.
By \lk{section*.2006}{Lemma\nobreakspace 15.3.6\null \nobreakspace\textup{{\textup  {(i)}}\null }}, $\operatorname{Shr}_a(H)$ is a PL automorphism of $D^n\times\Delta^k\times\Delta^p$ over $\Delta^k\times\Delta^p$ mapping every closed face of $D^n$ onto itself and equal to $\id$ on $\Gamma\times\Delta^p$ and outside $\Omega_a^\circ\subseteq\Omega_a$.
By \lk{construction.15.3.8}{Construction\nobreakspace 15.3.8\null } and \lk{section*.1383}{Lemma\nobreakspace 13.3.3\null \nobreakspace\textup{{\textup  {(iii)}}\null }}, $\operatorname{Transp}_a(E)=\operatorname{Shr}_a(H)^*\RadRef(E)=\{\operatorname{Shr}_a(H)^{-1}(S):S\in\RadRef(E)\}$, so $\operatorname{Shr}_a(H)$ maps the pieces of $\operatorname{Transp}_a(E)$ bijectively onto the strata of $\RadRef(E)$.

\emph{Step~1: $\operatorname{Transp}_a(E)$ is a substratification isomorphic to $\RadRef(E)$ via $\operatorname{Shr}_a(H)$.}
Because $\operatorname{Shr}_a(H)$ is a PL automorphism over $\Delta^k\times\Delta^p$ mapping every closed face of $D^n$ onto itself, it maps every open face of $D^n$ times every row of $\DSt{k}$ onto itself.
Hence, for every stratum $S$ of $\RadRef(E)$, the piece $\operatorname{Shr}_a(H)^{-1}(S)$ is nonempty, connected, and contained in one open face of $D^n$ times one row of $\DSt{k}$.
By \lk{section*.1383}{Lemma\nobreakspace 13.3.3\null \nobreakspace\textup{{\textup  {(iii)}}\null }}, $\operatorname{Transp}_a(E)\in\PLStrat$, with the frontier order preserved by $\operatorname{Shr}_a(H)$.
Hence $\operatorname{Transp}_a(E)$ is a substratification of $D^n\times\DSt{k}\times\Delta^p$ relative to cubical faces times rows (\lk{definition.13.2.11}{Definition\nobreakspace 13.2.11\null }), and $\operatorname{Shr}_a(H)\colon\operatorname{Transp}_a(E)\xrightarrow{\cong}\RadRef(E)$ is a $\Gamma$-relative isomorphism equal to $\id$ outside $\Omega_a$.

\emph{Step~2: $\operatorname{Transp}_a(E)$ has a radial collar.}
Choose $\rho'\in(\rho,1)$.
By \lk{section*.2018}{Proposition\nobreakspace 15.3.11\null \nobreakspace\textup{{\textup  {(ii)}}\null }}, $\operatorname{Transp}_a(E)|_{\{r\geq\rho'\}}=\Col_r(B)|_{\{r\geq\rho'\}}$.

\emph{Step~3: $\operatorname{Transp}_a(E)^\circ$ admits interior row charts.}
To verify that $\operatorname{Transp}_a(E)^\circ$ is flagged-stratified on $\mathring D^n\times\DSt{k}\times\Delta^p$ (\lk{definition.15.1.8}{Definition\nobreakspace 15.1.8\null }, \lk{corollary.13.4.44}{Corollary\nobreakspace 13.4.44\null }), fix $0\leq m\leq k$ and $z_0\in\mathring D^n\times\Row_m^k\times\Delta^p$, and put $\mathcal E=\operatorname{Transp}_a(E)^\circ|_{\mathring D^n\times\Row_m^k\times\Delta^p}$.
We exhibit a row chart of $\mathcal E$ at $z_0$ over $\Row_m^k\times\Delta^p$ (\lk{definition.13.2.16}{Definition\nobreakspace 13.2.16\null }).
By Step~1, $\mathcal E\in\PLStrat$ (\lk{lemma.11.2.36}{Lemma\nobreakspace 11.2.36\null }, \lk{lemma.11.2.42}{Lemma\nobreakspace 11.2.42\null }).
Hence a row chart at $z_0$ of the restriction of $\mathcal E$ to an open neighbourhood of $z_0$ is a row chart of $\mathcal E$ (\lk{lemma.15.2.25}{Lemma\nobreakspace 15.2.25\null }).

By \lk{section*.2012}{Lemma\nobreakspace 15.3.10\null \nobreakspace\textup{{\textup  {(i)}}\null }}, $z_0$ lies in $U_{\mathrm{in}}(a)$, $U_{\mathrm{out}}(a,\rho)$, or $Z(a)$.
\begin{enumerate}[label=\textup{(\alph*)}]
  \item Suppose $z_0\in U_{\mathrm{in}}(a)$, and put $U=U_{\mathrm{in}}(a)\cap(\mathring D^n\times\Row_m^k\times\Delta^p)$.
  On $U$, the PL function $v_a(T,q)=\max\{\tau,a(q)\}$ depends only on $(T,q)$ and takes values in $(0,1]$.
  For every $(x,T,q)\in U$, we have $r<v_a(T,q)$, and dividing $T$ by $v_a(T,q)>0$ preserves the row (\lk{convention.13.4.3}{Convention\nobreakspace 13.4.3\null }), so $\delta_{v_a}(U)\subseteq\mathring D^n\times\Row_m^k\times\Delta^p$.
  Because $E\in\Rad_{n,k,p}$, $E^\circ|_{\mathring D^n\times\Row_m^k\times\Delta^p}$ has a row chart at $\delta_{v_a}(z_0)$ over $\Row_m^k\times\Delta^p$ (\lk{section*.1921}{Definition\nobreakspace 15.1.8\null \nobreakspace\textup{{\textup  {(1)}}\null }}, \lk{corollary.13.4.44}{Corollary\nobreakspace 13.4.44\null }).
  Applying \lk{lemma.15.1.20}{Lemma\nobreakspace 15.1.20\null } on $U$ with $J_0=\varnothing$, $k'=k$, $m'=m$, $h=v_a$, $K=\{\bullet\}$, and directed map $T$ when $k\geq1$ yields a row chart of $(\delta_{v_a}|_U)^*E=\mathcal E|_U$ (\lk{section*.2013}{Lemma\nobreakspace 15.3.10\null \nobreakspace\textup{{\textup  {(ii)}}\null }}) at $z_0$ with open image $O'\subseteq U$, hence a row chart of $\mathcal E$ at $z_0$.
  \item Suppose $z_0\in U_{\mathrm{out}}(a,\rho)$, and put $U=U_{\mathrm{out}}(a,\rho)\cap(\mathring D^n\times\Row_m^k\times\Delta^p)$.
  Because $\RadRef(E)\in\Rad_{n,k,p}$, $\RadRef(E)^\circ|_{\mathring D^n\times\Row_m^k\times\Delta^p}$ has a row chart at $z_0$ over $\Row_m^k\times\Delta^p$ (\lk{section*.1921}{Definition\nobreakspace 15.1.8\null \nobreakspace\textup{{\textup  {(1)}}\null }}, \lk{corollary.13.4.44}{Corollary\nobreakspace 13.4.44\null }).
  Since $\samp_1(q)=q$ (\lk{notation.11.1.32}{Notation\nobreakspace 11.1.32\null }), for $h\equiv1$ the sampling map is the inclusion $U\hookrightarrow\mathring D^n\times\Row_m^k\times\Delta^p$.
  Applying \lk{lemma.15.1.20}{Lemma\nobreakspace 15.1.20\null } on $U$ with $J_0=\varnothing$, $k'=k$, $m'=m$, $h\equiv1$, $K=\{\bullet\}$, and directed map $T$ when $k\geq1$ yields a row chart of $\RadRef(E)|_U=\mathcal E|_U$ (\lk{section*.2014}{Lemma\nobreakspace 15.3.10\null \nobreakspace\textup{{\textup  {(iii)}}\null }}) at $z_0$ with open image $O'\subseteq U$, hence a row chart of $\mathcal E$ at $z_0$.
  \item Suppose $z_0\in Z(a)$.
  Set $O=\{0\}\times\{0\}\times\Delta^p$, the central stratum of $\RadRef(E)$ (\lk{section*.1982}{Construction\nobreakspace 15.2.16\null \nobreakspace\textup{{\textup  {(3)}}\null }}, \lk{construction.15.1.10}{Construction\nobreakspace 15.1.10\null }).
  By \lk{section*.2015}{Lemma\nobreakspace 15.3.10\null \nobreakspace\textup{{\textup  {(iv)}}\null }}, $m=0$, $\operatorname{Shr}_a(H)(z_0)=z_0$, and $z_0\in\operatorname{Shr}_a(H)^{-1}(O)$.
  Let $\varphi\colon V\times\Cone(L)\xrightarrow{\cong}\RadRef(E)|_W$ be a row chart of $\RadRef(E)^\circ|_{\mathring D^n\times\Row_0^k\times\Delta^p}$ at $z_0$ over $\Row_0^k\times\Delta^p$ (\lk{section*.1921}{Definition\nobreakspace 15.1.8\null \nobreakspace\textup{{\textup  {(1)}}\null }}, \lk{corollary.13.4.44}{Corollary\nobreakspace 13.4.44\null }).
  Because $\dim O-\dim(\Row_0^k\times\Delta^p)=0$, $\varphi$ has spatial dimension~$0$ (\lk{lemma.13.2.17}{Lemma\nobreakspace 13.2.17\null }) and satisfies $(\last_0,\pr_{\Row_0^k\times\Delta^p})\circ\varphi=\pr_V$ and $\varphi(V\times\{0\})=O\cap W$ (\lk{definition.13.2.16}{Definition\nobreakspace 13.2.16\null }).
  Since $\operatorname{Shr}_a(H)$ is a PL automorphism over $\Delta^k\times\Delta^p$ preserving $\mathring D^n\times\Delta^k\times\Delta^p$ and fixing $z_0$, the set $W'=\operatorname{Shr}_a(H)^{-1}(W)$ is an open neighbourhood of $z_0$ in $\mathring D^n\times\Row_0^k\times\Delta^p$.
  Hence the composite
  \[
    \operatorname{Shr}_a(H)^{-1}\circ\varphi\colon V\times\Cone(L)\xrightarrow{\;\cong\;}\mathcal E|_{W'}
  \]
  is a PL homeomorphism sending $V\times\{0\}$ onto $\operatorname{Shr}_a(H)^{-1}(O)\cap W'$.
  Because $\last_0$ is constant (\lk{notation.13.2.1}{Notation\nobreakspace 13.2.1\null }) and $\operatorname{Shr}_a(H)$ preserves $\pr_{\Row_0^k\times\Delta^p}$, it satisfies $(\last_0,\pr_{\Row_0^k\times\Delta^p})\circ(\operatorname{Shr}_a(H)^{-1}\circ\varphi)=\pr_V$, so it is a row chart of $\mathcal E$ at $z_0$ of spatial dimension~$0$.
\end{enumerate}
Hence $\operatorname{Transp}_a(E)\in\Rad_{n,k,p}$ with $\partial\operatorname{Transp}_a(E)=B=\partial E$ (\lk{definition.15.1.8}{Definition\nobreakspace 15.1.8\null }), and \lk{section*.2018}{Proposition\nobreakspace 15.3.11\null \nobreakspace\textup{{\textup  {(ii)}}\null }} gives $\pi_k^{\mathrm{rad}}(\operatorname{Transp}_a(E))=\pi_k^{\mathrm{rad}}(E)$ (\lk{notation.15.2.11}{Notation\nobreakspace 15.2.11\null }).

\emph{Step~4: $e_0^*\operatorname{Transp}_a(E)$ lies in $(\Cone^{\mathrm{rad}}_n)_p$.}
Let $w$ be a vertex of $\Delta^p$, and let $E_0$ be the vertex fibre of $e_0^*\operatorname{Transp}_a(E)$ over $w$.
By \lk{proposition.15.1.34}{Proposition\nobreakspace 15.1.34\null }, $E_0\in\Rad_{n,0,0}$ with $\partial E_0=(e_0^*B)|_w$.
Because $\operatorname{Shr}_a(H)$ is a PL automorphism over $\Delta^k\times\Delta^p$ mapping every closed face of $D^n$ onto itself, it restricts to a PL automorphism $\operatorname{Shr}_a(H)_w$ of $D^n\times\{e_0\}\times\{w\}\cong D^n$ mapping every closed face of $D^n$ onto itself.
Since $\operatorname{Shr}_a(H)$ maps the strata of $\operatorname{Transp}_a(E)$ onto those of $\RadRef(E)$, $\operatorname{Shr}_a(H)_w$ maps the connected components of the traces of $\operatorname{Transp}_a(E)$ on this fibre onto those of $\RadRef(E)$, and thus maps the pieces of $E_0$ onto those of $(e_0^*\RadRef(E))|_w$ (\lk{definition.13.2.9}{Definition\nobreakspace 13.2.9\null }).
Since $e_0^*\RadRef(E)=\operatorname{RAtom}(e_0^*B)$, external naturality (\lk{section*.1997}{Proposition\nobreakspace 15.2.28\null \nobreakspace\textup{{\textup  {(i)}}\null }}) gives $(e_0^*\RadRef(E))|_w=\operatorname{RAtom}((e_0^*B)|_w)=\operatorname{RAtom}(\partial E_0)$.
Thus $\operatorname{Shr}_a(H)_w^{-1}$ is a PL homeomorphism of $D^n$ preserving every closed face and mapping the pieces of $\operatorname{RAtom}(\partial E_0)$ onto those of $E_0$, so $E_0$ is a face-marked abstract cone (\lk{definition.15.1.11}{Definition\nobreakspace 15.1.11\null }).
Hence $e_0^*\operatorname{Transp}_a(E)\in(\Cone^{\mathrm{rad}}_n)_p$, and therefore $\operatorname{Transp}_a(E)\in((\Rad_{n,k})_{\mathrm{atom}})_p$ (\lk{notation.15.2.12}{Notation\nobreakspace 15.2.12\null }).
\end{proof}

\needspace{8\baselineskip}
\begin{proposition}[Cone transport retracts atomic families onto radial references]
\label{prop:cmod-radial-classification}
Let $k\geq0$.
The map $\RadRef_k\colon\ProfTail_{n,k}\to(\Rad_{n,k})_{\mathrm{atom}}$ (\lk{notation.15.2.11}{Notation\nobreakspace 15.2.11\null }, \lk{notation.15.2.12}{Notation\nobreakspace 15.2.12\null }, \lk{proposition.15.2.28}{Proposition\nobreakspace 15.2.28\null }) is a simplicial section of $\pi_k^{\mathrm{rad}}$, and $\RadRef_k\circ\pi_k^{\mathrm{rad}}$ is simplicially homotopic to $\id_{(\Rad_{n,k})_{\mathrm{atom}}}$ over $\ProfTail_{n,k}$, relative to $\RadRef_k(\ProfTail_{n,k})$.
In particular, geometric realization yields an equivalence in $\Spa$,
\[
  \abs{\pi_k^{\mathrm{rad}}}\colon\abs{(\Rad_{n,k})_{\mathrm{atom}}}\xrightarrow{\;\simeq\;}\abs{\ProfTail_{n,k}},
\]
with inverse $\abs{\RadRef_k}$.
\end{proposition}
\begin{proof}[prf:cmod-radial-classification]
By \lk{proposition.15.2.28}{Proposition\nobreakspace 15.2.28\null }\lk{section*.1997}{\textup{{\textup  {(i)}}\null }}--\lk{section*.1998}{\textup{{\textup  {(ii)}}\null }}, $\RadRef_k\colon\ProfTail_{n,k}\to(\Rad_{n,k})_{\mathrm{atom}}$ is a simplicial map with $\pi_k^{\mathrm{rad}}\circ\RadRef_k=\id_{\ProfTail_{n,k}}$.
Fix $p\geq0$, $E\in((\Rad_{n,k})_{\mathrm{atom}})_p$, and an ordinal map $\zeta\colon[p]\to[1]$.
Define the affine map $a_\zeta\colon\Delta^p\to[0,1]$ by $a_\zeta(q)=\sum_{j=0}^p\zeta(j)q_j$ for $q\in\Delta^p$, and put $\mathcal H(E,\zeta)=\operatorname{Transp}_{a_\zeta}(E)$.
By \lk{lemma.15.3.12}{Lemma\nobreakspace 15.3.12\null }, $\mathcal H(E,\zeta)\in((\Rad_{n,k})_{\mathrm{atom}})_p$ and $\pi_k^{\mathrm{rad}}(\mathcal H(E,\zeta))=\pi_k^{\mathrm{rad}}(E)$.
For every $p'\geq0$ and every ordinal map $\sigma\colon[p']\to[p]$, we have $a_\zeta\circ\abs{\sigma}=a_{\zeta\sigma}$, so \lk{section*.2020}{Proposition\nobreakspace 15.3.11\null \nobreakspace\textup{{\textup  {(iv)}}\null }} yields
\[
  \abs{\sigma}^*\mathcal H(E,\zeta)
  =\operatorname{Transp}_{a_\zeta\circ\abs{\sigma}}(\abs{\sigma}^*E)
  =\mathcal H(\abs{\sigma}^*E,\zeta\sigma).
\]
As $p$, $E$, and $\zeta$ vary, these maps assemble into a simplicial map $\mathcal H\colon(\Rad_{n,k})_{\mathrm{atom}}\times\Delta^1\to(\Rad_{n,k})_{\mathrm{atom}}$ over $\ProfTail_{n,k}$.
By \lk{section*.2017}{Proposition\nobreakspace 15.3.11\null \nobreakspace\textup{{\textup  {(i)}}\null }}, $\mathcal H(-,0)=\RadRef_k\circ\pi_k^{\mathrm{rad}}$ and $\mathcal H(-,1)=\id_{(\Rad_{n,k})_{\mathrm{atom}}}$.
By \lk{section*.2019}{Proposition\nobreakspace 15.3.11\null \nobreakspace\textup{{\textup  {(iii)}}\null }}, for every $m\geq0$, every $b\in(\ProfTail_{n,k})_m$, and every $\zeta'\colon[m]\to[1]$, one has $\mathcal H(\RadRef_k(b),\zeta')=\RadRef_k(b)$, so $\mathcal H$ is relative to $\RadRef_k(\ProfTail_{n,k})$.
Because geometric realization preserves finite products (\lk{proposition.A.9.8}{Proposition\nobreakspace A.9.8\null }), $\abs{\pi_k^{\mathrm{rad}}}\colon\abs{(\Rad_{n,k})_{\mathrm{atom}}}\xrightarrow{\simeq}\abs{\ProfTail_{n,k}}$ is an equivalence in $\Spa$ with inverse $\abs{\RadRef_k}$.
\end{proof}

\begin{lemma}[The profile--tail pullback is a homotopy pullback]
\label{lem:cmod-profile-tail}
Let $k\geq1$.
The canonical map to the pullback in $\Spa$
\[
  \abs{\ProfTail_{n,k}}=\abs{\ProfOp_{n,k}\times_{\ProfOp_{n,k-1}}\Rad_{n,k-1}}
  \longrightarrow
  \abs{\ProfOp_{n,k}}\times_{\abs{\ProfOp_{n,k-1}}}\abs{\Rad_{n,k-1}}
\]
(\lk{notation.15.2.11}{Notation\nobreakspace 15.2.11\null }) is an equivalence.
\end{lemma}
\begin{proof}[prf:cmod-profile-tail]
Write $P_j=\ProfOp_{n,j}$ ($j=k-1,k$), and compare the strict pullbacks along $d_0\colon P_k\to P_{k-1}$ with the pullbacks in $\Spa$ across the collar-comparison zigzag $\Norm_{n,k-1}\xleftarrow{\pi_{\Norm,k-1}}\Norm^{\mathrm{wd}}_{n,k-1}\xrightarrow{\operatorname{ch}_{\Norm\to\Rad,k-1}}\Rad_{n,k-1}$ (\lk{lemma.15.1.47}{Lemma\nobreakspace 15.1.47\null }) by the commutative diagram
\[
  \dg{159}{386.2174pt}{29.39134pt}{29.39134pt}
\]
The vertical arrows are the canonical comparison maps, which are natural over $P_{k-1}$.
The top horizontal arrows are realizations of weak equivalences of strict pullbacks by \lk{theorem.15.1.48}{Theorem\nobreakspace 15.1.48\null } applied to $d_0\colon\ProfOp_{n,k}\to\ProfOp_{n,k-1}$.
The bottom horizontal arrows are equivalences by \lk{theorem.15.1.48}{Theorem\nobreakspace 15.1.48\null } with $X=\ProfOp_{n,k-1}$.
Because $\partial\colon\Norm_{n,k-1}\to\ProfOp_{n,k-1}$ is a Kan fibration (\lk{section*.1613}{Theorem\nobreakspace 13.11.21\null \nobreakspace\textup{{\textup  {(i)}}\null }}), the left vertical arrow is an equivalence (\lk{lemma.13.1.2}{Lemma\nobreakspace 13.1.2\null }).
Hence the right vertical arrow is an equivalence.
\end{proof}

\begin{convention}[Arrays in degree $-1$ and in dimension $0$]
\label{conv:cmod-degree-minus-one}
Set $\PastR{n}_{-1}=\partial\PastR{n}_{-1}=\ast$ and $\ArrayR{n}_{-1}=\{\bullet\}$, and let $d_0$ out of degree~$0$ be the unique map to the point.
In dimension $0$, $\ArrayR{0}_\bullet=\const_{\{\bullet\}}\colon\Delta^{\op}\to\Free_0$ (\lk{definition.14.5.5}{Definition\nobreakspace 14.5.5\null }, \lk{notation.14.9.15}{Notation\nobreakspace 14.9.15\null }).
\end{convention}

\begin{notation}[The boundary--tail attaching homotopy]
\label{not:cmod-attaching-homotopy}
Let $n\geq1$ and $k\geq0$ (\lk{convention.15.3.15}{Convention\nobreakspace 15.3.15\null }).
Let $\theta_k\colon d_0\circ\partial\simeq\partial\circ d_0$ be the homotopy of maps $\PastR{n}_k\to\partial\PastR{n}_{k-1}$, and of their restrictions along $\gamma\colon\Gen_n(\ArrayR{n}_k)\to\PastR{n}_k$ (\lk{theorem.14.9.14}{Theorem\nobreakspace 14.9.14\null }), given for $k\geq1$ by the simplicial naturality of $\partial\colon\PastR{n}_\bullet\to\partial\PastR{n}_\bullet$ at the map $[k]\to[k-1]$ of $\Delta^{\op}$ opposite to $\delta^0\colon[k-1]\to[k]$, $\delta^0(t)=t+1$ (\lk{construction.13.9.2}{Construction\nobreakspace 13.9.2\null }, \lk{definition.13.9.5}{Definition\nobreakspace 13.9.5\null }, \lk{section*.1722}{Theorem\nobreakspace 14.5.11\null \nobreakspace\textup{{\textup  {(i)}}\null }}) and for $k=0$ by terminality of $\partial\PastR{n}_{-1}=\ast$.
\end{notation}

\begin{definition}[Geometric cone]
\label{def:cmod-geometric-cone}
Let $n\geq1$.
The \emph{geometric cone} $\Cone\colon\partial\PastR{n}_0\to\Gen_n(\ArrayR{n}_0)$ is the composite in $\Spa$
\begin{equations*}[rL]
  \partial\PastR{n}_0
  &\xleftarrow[\;\simeq\;]{\;\abs{\operatorname{int}}\;}
  \abs{\ProfOp_{n,0}}
  \xrightarrow{\;\abs{\operatorname{RAtom}}\;}
  \abs{\Cone^{\mathrm{rad}}_n}\\
  &\xleftarrow[\;\simeq\;]{\;\abs{\operatorname{ch}_{\Norm\to\Rad,0}}\;}
  \abs{\Cone^{\mathrm{wd}}_n}
  \xrightarrow[\;\simeq\;]{\;\abs{\pi_{\Norm,0}}\;}
  \abs{\Cone^{\mathrm{nor}}_n}
  \xrightarrow{\;\simeq\;}
  \Gen_n\bigl(\ArrayR{n}_0\bigr)
\end{equations*}
with the two leftward equivalences inverted, where $\abs{\operatorname{RAtom}}$ is induced by $B\mapsto\operatorname{RAtom}(B)$ (\lk{section*.1997}{Proposition\nobreakspace 15.2.28\null \nobreakspace\textup{{\textup  {(i)}}\null }}), the middle zigzag is \lk{corollary.15.1.49}{Corollary\nobreakspace 15.1.49\null }, the left equivalence is \lk{corollary.13.9.4}{Corollary\nobreakspace 13.9.4\null }, and the right equivalence restricts the normal-model and top-cell equivalences (\lk{corollary.13.9.4}{Corollary\nobreakspace 13.9.4\null }, \lk{section*.1722}{Theorem\nobreakspace 14.5.11\null \nobreakspace\textup{{\textup  {(i)}}\null }}) to the atomic components (\lk{definition.14.7.3}{Definition\nobreakspace 14.7.3\null }, \lk{section*.1794}{Proposition\nobreakspace 14.7.21\null \nobreakspace\textup{{\textup  {(i)}}\null }}, \lk{theorem.14.9.14}{Theorem\nobreakspace 14.9.14\null }).
\end{definition}

\begin{theorem}[The Cone Classification]
\label{thm:cmod-cone}
Let $n\geq1$ and $k\geq0$ (\lk{convention.15.3.15}{Convention\nobreakspace 15.3.15\null }).
\begin{enumerate}[label=\textup{(\roman*)}]
  \item\ilb{item:cmod-cone-generators-classified-boundary-directed-tail} The map $(\partial,d_0)$ formed with the attaching homotopy $\theta_k$ (\lk{notation.15.3.16}{Notation\nobreakspace 15.3.16\null }) is an equivalence of spaces
  \[
    (\partial,d_0)\colon\Gen_n\bigl(\ArrayR{n}_k\bigr)\xrightarrow{\ \simeq\ }\partial\PastR{n}_k\times_{\partial\PastR{n}_{k-1}}\PastR{n}_{k-1}.
  \]
  \item\ilb{item:cmod-cone-geometric-coning-inverts-boundary-map} The geometric cone $\Cone\colon\partial\PastR{n}_0\xrightarrow{\simeq}\Gen_n(\ArrayR{n}_0)$ (\lk{definition.15.3.17}{Definition\nobreakspace 15.3.17\null }) is inverse to $\partial\colon\Gen_n(\ArrayR{n}_0)\xrightarrow{\simeq}\partial\PastR{n}_0$.
\end{enumerate}
\end{theorem}
\begin{proof}[prf:cmod-cone]
\emph{Step~1: identification with the normal profile--tail map.}
For $k=0$, interpret $\abs{\ProfOp_{n,0}}\times_{\abs{\ProfOp_{n,-1}}}\abs{\Norm_{n,-1}}$ as $\abs{\ProfOp_{n,0}}$ and $\abs{\ProfOp_{n,0}}\times_{\abs{\ProfOp_{n,-1}}}\abs{\Rad_{n,-1}}$ as $\abs{\ProfOp_{n,0}}$.
Consider the square in $\Spa$:
\[
  \dg{160}{311.1554pt}{31.77075pt}{28.92497pt}
\]
Here the right vertical equivalence is induced by the bisimplicial normal-model isomorphism $\operatorname{int}$ (\lk{corollary.13.9.4}{Corollary\nobreakspace 13.9.4\null }, \lk{definition.13.9.5}{Definition\nobreakspace 13.9.5\null }).
The left vertical equivalence restricts $\abs{\operatorname{int}}\colon\abs{\Norm_{n,k}}\xrightarrow{\simeq}\PastR{n}_k$ to the atomic components $\abs{(\Norm_{n,k})_{\mathrm{atom}}}\xrightarrow{\simeq}(\PastR{n}_k)_{\mathrm{atom}}$ (\lk{notation.15.2.12}{Notation\nobreakspace 15.2.12\null }, \lk{definition.14.7.3}{Definition\nobreakspace 14.7.3\null }, \lk{section*.1794}{Proposition\nobreakspace 14.7.21\null \nobreakspace\textup{{\textup  {(i)}}\null }}) and composes with the top-generator identification $(\PastR{n}_k)_{\mathrm{atom}}\simeq\Gen_n(\ArrayR{n}_k)$ (\lk{theorem.14.9.14}{Theorem\nobreakspace 14.9.14\null }, \lk{section*.1722}{Theorem\nobreakspace 14.5.11\null \nobreakspace\textup{{\textup  {(i)}}\null }}).
By \lk{corollary.13.9.4}{Corollary\nobreakspace 13.9.4\null } and \lk{section*.1720}{Proposition\nobreakspace 14.5.9\null \nobreakspace\textup{{\textup  {(ii)}}\null }} (\lk{equation.14.1}{Equation\nobreakspace 14.1\null }), these vertical equivalences intertwine the strict simplicial identity $d_0\circ\partial=\partial\circ d_0$ on $\Norm_{n,\bullet}\to\ProfOp_{n,\bullet}$ with the attaching homotopy $\theta_k$ (\lk{notation.15.3.16}{Notation\nobreakspace 15.3.16\null }), so the square commutes in $\Spa$.

\emph{Step~2: the collar-comparison square.}
The bisimplicial zigzag $\Norm_{n,j}\xleftarrow{\pi_{\Norm,j}}\Norm^{\mathrm{wd}}_{n,j}\xrightarrow{\operatorname{ch}_{\Norm\to\Rad,j}}\Rad_{n,j}$ (\lk{lemma.15.1.47}{Lemma\nobreakspace 15.1.47\null }) commutes strictly with $d_0$ and $\partial$, induces equivalences on realizations (\lk{theorem.15.1.48}{Theorem\nobreakspace 15.1.48\null }), and restricts to weak equivalences on the atomic families (\lk{corollary.15.1.49}{Corollary\nobreakspace 15.1.49\null }).
It therefore gives a commutative square in $\Spa$ with vertical equivalences:
\[
  \dg{161}{273.82822pt}{30.50406pt}{29.16516pt}
\]

\emph{Step~3: the bottom map is an equivalence.}
For $k=0$, both targets in Step~2 are $\abs{\ProfOp_{n,0}}=\abs{\ProfTail_{n,0}}$ (\lk{notation.15.2.11}{Notation\nobreakspace 15.2.11\null }), and the bottom map is $\abs{\pi_0^{\mathrm{rad}}}$.
For $k\geq1$, under the profile--tail equivalence $\abs{\ProfTail_{n,k}}\xrightarrow{\simeq}\abs{\ProfOp_{n,k}}\times_{\abs{\ProfOp_{n,k-1}}}\abs{\Rad_{n,k-1}}$ (\lk{lemma.15.3.14}{Lemma\nobreakspace 15.3.14\null }), the bottom map identifies with $\abs{\pi_k^{\mathrm{rad}}}$.
By \lk{proposition.15.3.13}{Proposition\nobreakspace 15.3.13\null }, $\abs{\pi_k^{\mathrm{rad}}}$ is an equivalence for every $k\geq0$, with inverse $\abs{\RadRef_k}$.
By the squares of Steps~1 and~2, $(\partial,d_0)$ is an equivalence, proving~\lk{section*.2025}{\textup{{\textup  {(i)}}\null }}.

\emph{Step~4: the degree-$0$ inverse is $\Cone$.}
At $k=0$, the inverse of the bottom map $\abs{\pi_0^{\mathrm{rad}}}=\abs{\partial}\colon\abs{\Cone^{\mathrm{rad}}_n}\xrightarrow{\simeq}\abs{\ProfOp_{n,0}}$ is $\abs{\RadRef_0}=\abs{\operatorname{RAtom}}$ (\lk{proposition.15.3.13}{Proposition\nobreakspace 15.3.13\null }, \lk{construction.15.2.16}{Construction\nobreakspace 15.2.16\null }).
Transporting $\abs{\operatorname{RAtom}}$ around the vertical equivalences of Steps~1 and~2 yields the composite $\Cone$ of \lk{definition.15.3.17}{Definition\nobreakspace 15.3.17\null }, which is therefore inverse to $\partial\colon\Gen_n(\ArrayR{n}_0)\xrightarrow{\simeq}\partial\PastR{n}_0$, proving~\lk{section*.2026}{\textup{{\textup  {(ii)}}\null }}.
\end{proof}

\begin{remark}[Atomic families are cones]
\label{rem:cmod-cone-meaning}
By \lk{section*.2025}{Theorem\nobreakspace 15.3.18\null \nobreakspace\textup{{\textup  {(i)}}\null }}, a compact pasting family over $\DSt{k}$ that is atomic at the initial vertex $e_0$ is determined, up to contractible choice, by its boundary profile and its $d_0$-tail.
After a change of its collar to a radial collar (\lk{lemma.15.1.47}{Lemma\nobreakspace 15.1.47\null }), its closed-cube model is an atomic normal radial family $E$, which is $\Gamma$-relatively isomorphic to $\RadRef_k(\pi_k^{\mathrm{rad}}(E))$ (\lk{theorem.15.2.33}{Theorem\nobreakspace 15.2.33\null }).
\end{remark}

\section{The Compact Moduli Theorem}\label{sec:cmod-compact-moduli-theorem}

After truncation, the Cone Classification verifies the criterion in Cofree Recognition (\lk{theorem.9.3.9}{Theorem\nobreakspace 9.3.9\null }) in positive dimensions.
In dimension $0$, the criterion follows from $\ArrayR{0}_\bullet=\const_{\{\bullet\}}$ (\lk{convention.15.3.15}{Convention\nobreakspace 15.3.15\null }).

\begin{construction}[The support-chain map and the molecule map]
\label{con:cmod-support-chain-map}
Let $n\geq0$ (\lk{convention.15.3.15}{Convention\nobreakspace 15.3.15\null }).
By \lk{theorem.14.9.14}{Theorem\nobreakspace 14.9.14\null } and \lk{proposition.14.9.16}{Proposition\nobreakspace 14.9.16\null } (\lk{notation.14.9.15}{Notation\nobreakspace 14.9.15\null }), $\ArrayR{n}_\bullet$ belongs to $\Fun^{\Inert}_0(\Delta^{\op},\Free_n)$ (\lk{definition.9.2.12}{Definition\nobreakspace 9.2.12\null }).
Let
\[
  \sigma_{\ArrayR{n}_\bullet}\colon\Map\bigl(-,\ArrayR{n}_\bullet\bigr)\longrightarrow\Mol(-)_\bullet
  \qquad\text{in }\Fun\bigl(\Delta^{\op},\Fun(\Free_n^{\op},\Spa)\bigr)
\]
be the tail-support comparison of \lk{construction.9.3.5}{Construction\nobreakspace 9.3.5\null } and \lk{theorem.9.3.6}{Theorem\nobreakspace 9.3.6\null }, sending $f\colon D\to\ArrayR{n}_k$ to the chain of supports of $f,d_0f,\ldots,d_0^k f$ (\lk{construction.9.2.5}{Construction\nobreakspace 9.2.5\null }).
Write $N_1(\Mol_n)_k=\Fun([k],\Mol_n)^{\simeq}$ for the complete Segal nerve of $\Mol_n$ (\lk{theorem.A.3.6}{Theorem\nobreakspace A.3.6\null } at $n=1$, \lk{corollary.3.1.17}{Corollary\nobreakspace 3.1.17\null }).
Evaluation on the globe identifies $N_1(\Mol_n)$ with $\Mol(c_n)_\bullet$ (\lk{definition.3.1.1}{Definition\nobreakspace 3.1.1\null }, \lk{corollary.9.2.15}{Corollary\nobreakspace 9.2.15\null }).
The \emph{molecule map} in $\Fun(\Delta^{\op},\Spa)$ is the composite
\[
  \mol\colon\PastR{n}_\bullet
  \xrightarrow{\;\simeq\;}
  \Map\bigl(c_n,\ArrayR{n}_\bullet\bigr)
  \xrightarrow{\;\sigma_{\ArrayR{n}_\bullet,c_n}\;}
  \Mol(c_n)_\bullet=N_1(\Mol_n),
\]
where the first arrow is the natural equivalence of \lk{section*.1722}{Theorem\nobreakspace 14.5.11\null \nobreakspace\textup{{\textup  {(i)}}\null }} and \lk{theorem.14.9.14}{Theorem\nobreakspace 14.9.14\null } (for $n\geq1$) and of \lk{definition.13.6.2}{Definition\nobreakspace 13.6.2\null }, \lk{definition.13.9.5}{Definition\nobreakspace 13.9.5\null }, and \lk{section*.61}{Proposition\nobreakspace 1.1.28\null \nobreakspace\textup{{\textup  {(ii)}}\null }} (for $n=0$).
\end{construction}

\begin{theorem}[The Compact Moduli Theorem]
\label{thm:cmod-compact-moduli}
Let $n\geq0$.
\begin{enumerate}[label=\textup{(\roman*)}]
  \item\ilb{item:cmod-compact-moduli-support-chains}
  For every $D\in\Free_n$ and $[k]\in\Delta^{\op}$, the support-chain map of \lk{construction.15.4.1}{Construction\nobreakspace 15.4.1\null } is an equivalence
  \[
    \sigma_{\ArrayR{n}_\bullet}\colon
    \Map(D,\ArrayR{n}_k)\xrightarrow{\;\simeq\;}\Mol(D)_k
  \]
  natural in $D\in\Free_n^{\op}$ and $[k]\in\Delta^{\op}$.
  \item\ilb{item:cmod-compact-moduli-molecules}
  The molecule map of \lk{construction.15.4.1}{Construction\nobreakspace 15.4.1\null } is an equivalence of complete Segal spaces
  \[
    \mol\colon\PastR{n}\xrightarrow{\;\simeq\;}\Mol_n.
  \]
  \item\ilb{item:cmod-compact-moduli-universal-chains}
  The comparison of \lk{corollary.9.3.7}{Corollary\nobreakspace 9.3.7\null } is an equivalence
  \[
    \Psi_{\ArrayR{n}_\bullet}\colon\ArrayR{n}_\bullet\xrightarrow{\;\simeq\;}\UChain{n}{\bullet}
    \qquad\text{in }\Fun(\Delta^{\op},\Free_n).
  \]
\end{enumerate}
\end{theorem}
\begin{proof}[prf:cmod-compact-moduli]
{\emergencystretch=3em
\emph{Assertion~\lk{section*.2028}{\textup{{\textup  {(i)}}\null }}.}
The array $\ArrayR{n}_\bullet$ has inert initial-vertex operators and truncations $(\ArrayR{n}_\bullet)_{\leq j}\simeq\ArrayR{j}_\bullet$ for $0\leq j\leq n$ (\lk{theorem.14.9.14}{Theorem\nobreakspace 14.9.14\null }, \lk{proposition.14.9.16}{Proposition\nobreakspace 14.9.16\null }, \lk{section*.1914}{Corollary\nobreakspace 14.9.17\null \nobreakspace\textup{{\textup  {(i)}}\null }}).
By \lk{theorem.9.3.9}{Theorem\nobreakspace 9.3.9\null }, it suffices to verify clause~\lk{section*.1161}{\textup{{\textup  {(iii)}}\null }}.
Fix $k\geq0$.\par}

For $j=0$, the boundary is empty.
The generator map $\gamma_{\Gen(\ArrayR{n}_k),0}$ is an equivalence
\[
\Gen_0(\ArrayR{n}_k)\xrightarrow{\simeq}\Map(c_0,\ArrayR{n}_k)
\]
(\lk{definition.2.1.8}{Definition\nobreakspace 2.1.8\null }, \lk{corollary.2.4.1}{Corollary\nobreakspace 2.4.1\null }).
It suffices to show that
\[
  \Map(c_0,d_0)\colon\Map\bigl(c_0,\ArrayR{n}_k\bigr)\longrightarrow\Map\bigl(c_0,\ArrayR{n}_{k-1}\bigr)
\]
is an equivalence.
By the truncation $(\ArrayR{n}_\bullet)_{\leq0}\simeq\ArrayR{0}_\bullet=\const_{\{\bullet\}}$ (\lk{section*.1914}{Corollary\nobreakspace 14.9.17\null \nobreakspace\textup{{\textup  {(i)}}\null }}, \lk{convention.15.3.15}{Convention\nobreakspace 15.3.15\null }, \lk{section*.54}{Proposition\nobreakspace 1.1.24\null \nobreakspace\textup{{\textup  {(i)}}\null }}, \lk{section*.61}{Proposition\nobreakspace 1.1.28\null \nobreakspace\textup{{\textup  {(ii)}}\null }}), both mapping spaces are contractible, so $\Map(c_0,d_0)$ is an equivalence.

For $1\leq j\leq n$, use truncation.
By \lk{corollary.9.3.10}{Corollary\nobreakspace 9.3.10\null } and \lk{section*.1914}{Corollary\nobreakspace 14.9.17\null \nobreakspace\textup{{\textup  {(i)}}\null }}, the $j$-dimensional generator-boundary square of $d_0\colon\ArrayR{n}_k\to\ArrayR{n}_{k-1}$ identifies with the top-dimensional generator square of $d_0\colon\ArrayR{j}_k\to\ArrayR{j}_{k-1}$:
\[
  \dg{162}{256.1745pt}{29.64864pt}{29.9637pt}
\]
Under the natural equivalences $\Map(c_j,\ArrayR{j}_\bullet)\simeq\PastR{j}_\bullet$ and $\Map(\partial c_j,\ArrayR{j}_\bullet)\simeq\partial\PastR{j}_\bullet$ (\lk{section*.1722}{Theorem\nobreakspace 14.5.11\null \nobreakspace\textup{{\textup  {(i)}}\null }}, \lk{theorem.14.9.14}{Theorem\nobreakspace 14.9.14\null }), this square is cartesian by \lk{section*.2025}{Theorem\nobreakspace 15.3.18\null \nobreakspace\textup{{\textup  {(i)}}\null }} applied in dimension~$j$.

\emph{Assertion~\lk{section*.2029}{\textup{{\textup  {(ii)}}\null }}.}
Evaluate the support-chain equivalence at $D=c_n\in\Free_n$ (\lk{lemma.2.1.9}{Lemma\nobreakspace 2.1.9\null }).
By \lk{corollary.9.2.15}{Corollary\nobreakspace 9.2.15\null }, its target is the complete Segal nerve of $\Mol_n$.
This nerve presents $\Mol_n$ by \lk{theorem.A.3.6}{Theorem\nobreakspace A.3.6\null } in dimension one and \lk{corollary.3.1.17}{Corollary\nobreakspace 3.1.17\null }.
Its composite with $\PastR{n}_\bullet\simeq\Map(c_n,\ArrayR{n}_\bullet)$ is the molecule map of \lk{construction.15.4.1}{Construction\nobreakspace 15.4.1\null }.

\emph{Assertion~\lk{section*.2030}{\textup{{\textup  {(iii)}}\null }}.}
The equivalence of the support-chain comparison implies the universal-chain equivalence by \lk{theorem.9.3.9}{Theorem\nobreakspace 9.3.9\null }.
\end{proof}

\begin{corollary}[Universal chains of arrays]
\label{cor:cmod-arrays-uchain}
The universal-chain comparison is an equivalence by \lk{section*.2030}{Theorem\nobreakspace 15.4.2\null \nobreakspace\textup{{\textup  {(iii)}}\null }}.
\end{corollary}

\begin{corollary}[Faces of arrays are cofree]
\label{cor:cmod-d0-cofree}
Let $n\geq1$.
For every $k\geq0$, the face $d_0\colon\ArrayR{n}_k\to\ArrayR{n}_{k-1}$ is cofree (\lk{definition.9.1.1}{Definition\nobreakspace 9.1.1\null }, \lk{convention.15.3.15}{Convention\nobreakspace 15.3.15\null }).
\end{corollary}
\begin{proof}[prf:cmod-d0-cofree]
By \lk{section*.2028}{Theorem\nobreakspace 15.4.2\null \nobreakspace\textup{{\textup  {(i)}}\null }}, the support-chain comparison of the array is an equivalence.
Cofree Recognition converts this condition into cofreeness of every first-face map (\lk{theorem.9.3.9}{Theorem\nobreakspace 9.3.9\null }, \lk{section*.1160}{Theorem\nobreakspace 9.3.9\null \nobreakspace\textup{{\textup  {(ii)}}\null }}).
\end{proof}

\begin{definition}[The molecule of a pasting diagram]
\label{def:cmod-molecule}
For $n\geq0$ and a compact pasting diagram $Y\in\PastR{n}_0$, the \emph{molecule} of $Y$ is $\mol(Y)\in\Mol_n$ (\lk{construction.15.4.1}{Construction\nobreakspace 15.4.1\null }).
By \lk{theorem.15.4.2}{Theorem\nobreakspace 15.4.2\null }, $\mol(Y)$ determines $Y$ up to equivalence in $\PastR{n}_0$.
\end{definition}

\endgroup 
\begingroup 
\nn{}

\chapter{The compact dictionary}\label{chap:cdict}

The degree-zero array $\ArrayR{n}_0$ is the universal free $(\infty,n)$-category $\Univ{n}$ (\lk{theorem.16.1.1}{Theorem\nobreakspace 16.1.1\null }).
Its $j$-cells form $\PastR{j}_0\simeq\Mol_j^{\simeq}$ (\lk{corollary.16.1.2}{Corollary\nobreakspace 16.1.2\null }).
The geometric cone corresponds to the atom functor $\At$ (\lk{proposition.16.1.5}{Proposition\nobreakspace 16.1.5\null }).
The inert classifier sends each generator of positive dimension to the geometric cone on the image of its boundary (\lk{corollary.16.1.6}{Corollary\nobreakspace 16.1.6\null }).
Under $\mol$, the face $\partial_j^\epsilon$ corresponds to end restriction in coordinate $j+1$ followed by removal of the $n-1-j$ invariant tail coordinates, and the unit $\walkingid^*$ to the product with $\R$ (\lk{proposition.16.1.11}{Proposition\nobreakspace 16.1.11\null }).
The geometric globe $\GlobeR{j}{n}$ represents $(\walkingid^{n-j})^*c_j$ (\lk{proposition.16.1.12}{Proposition\nobreakspace 16.1.12\null }).
Cells of a free category $\Free X$ are colimits of $X$-labelled pasting diagrams over their spaces of shapes (\lk{proposition.16.2.1}{Proposition\nobreakspace 16.2.1\null }).
A pasting-labellable shape has contractible moduli (\lk{corollary.16.2.3}{Corollary\nobreakspace 16.2.3\null }).
Coordinate reflections act on compact pasting diagrams (\lk{lemma.16.3.2}{Lemma\nobreakspace 16.3.2\null }).
For every $1\leq i\leq n$, the reflection $r_i$ of the $i$th coordinate corresponds under $\mol$ to the duality $(-)^{\opd{i}}$ reversing $i$-cells, as \lk{chapter.23}{Chapter\nobreakspace 23\null } proves (\lk{corollary.23.2.16}{Corollary\nobreakspace 23.2.16\null }).
The flag projections give local PL coordinates on every stratum (\lk{proposition.16.4.1}{Proposition\nobreakspace 16.4.1\null }).

This chapter relies on \lk{section.A.3}{Section\nobreakspace A.3\null } and \lk{section.A.11}{Section\nobreakspace A.11\null } of the literature appendix.

\section{The universal object and the dictionary}\label{sec:cdict-universal-dictionary}

The degree-zero array $\ArrayR{n}_0$ is the universal free $(\infty,n)$-category (\lk{theorem.16.1.1}{Theorem\nobreakspace 16.1.1\null }).
Evaluating $\mol$ on its cells gives the dictionary below.

\begin{theorem}[The degree-zero array is the universal free $(\infty,n)$-category]
\label{thm:cdict-universal-array}
Let $n\geq0$.
The degree-$0$ component
\[
  \Psi_{\ArrayR{n}_\bullet,0}\colon\ArrayR{n}_0\xrightarrow{\;\simeq\;}\Univ{n}
\]
of \lk{corollary.15.4.3}{Corollary\nobreakspace 15.4.3\null } is an inert equivalence.
\end{theorem}
\begin{proof}[prf:cdict-universal-array]
By \lk{corollary.15.4.3}{Corollary\nobreakspace 15.4.3\null } and \lk{proposition.9.2.11}{Proposition\nobreakspace 9.2.11\null }, evaluating $\Psi_{\ArrayR{n}_\bullet}$ at degree~$0$ yields an equivalence
\[
  \Psi_{\ArrayR{n}_\bullet,0}\colon\ArrayR{n}_0\xrightarrow{\;\simeq\;}\UChain{n}{0}=\Univ{n}.
\]
By \lk{section*.1156}{Corollary\nobreakspace 9.3.7\null \nobreakspace\textup{{\textup  {(ii)}}\null }}, this equivalence is inert.
Hence $\Psi_{\ArrayR{n}_\bullet,0}$ is the unique inert functor $\ArrayR{n}_0\inertto\Univ{n}$ of \lk{corollary.2.7.6}{Corollary\nobreakspace 2.7.6\null }.
\end{proof}

\begin{corollary}[Cells of the universal array are compact pasting diagrams]
\label{cor:cdict-universal-cells}
Let $n\geq0$.
For every $0\leq j\leq n$, truncation to $\ArrayR{j}_0$ and $\mol$ (\lk{theorem.15.4.2}{Theorem\nobreakspace 15.4.2\null }) induce equivalences
\[
  \Map\bigl(c_j,\ArrayR{n}_0\bigr)
  \xrightarrow{\;\simeq\;}
  \PastR{j}_0
  \xrightarrow[\;\mol\;]{\;\simeq\;}
  \Mol_j^{\simeq}.
\]
\end{corollary}
\begin{proof}[prf:cdict-universal-cells]
Let $0\leq j\leq n$.
By \lk{section*.54}{Proposition\nobreakspace 1.1.24\null \nobreakspace\textup{{\textup  {(i)}}\null }} and \lk{section*.1914}{Corollary\nobreakspace 14.9.17\null \nobreakspace\textup{{\textup  {(i)}}\null }}, truncation induces an equivalence
\[
  \Map\bigl(c_j,\ArrayR{n}_0\bigr)
  \xrightarrow{\;\simeq\;}
  \Map\bigl(c_j,\ArrayR{j}_0\bigr).
\]
For $j=0$, we have $\ArrayR{0}_0=\{\bullet\}$ and $\PastR{0}_0\simeq\ast$ (\lk{section*.61}{Proposition\nobreakspace 1.1.28\null \nobreakspace\textup{{\textup  {(ii)}}\null }}, \lk{definition.13.9.5}{Definition\nobreakspace 13.9.5\null }).
For $j\geq1$, \lk{section*.1722}{Theorem\nobreakspace 14.5.11\null \nobreakspace\textup{{\textup  {(i)}}\null }} gives $\Map(c_j,\ArrayR{j}_0)\simeq\PastR{j}_0$.
In every dimension $0\leq j\leq n$, \lk{theorem.15.4.2}{Theorem\nobreakspace 15.4.2\null } gives $\mol\colon\PastR{j}_0\xrightarrow{\simeq}\Mol_j^{\simeq}$.
\end{proof}

\begin{notation}[Boundary molecule equivalence]
\label{not:cdict-boundary-mol}
For $j\geq1$, write $\partial\mol$ for the composite equivalence
\[
  \partial\mol\colon
  \partial\PastR{j}_0
  \;\simeq\;
  \Map\bigl(\partial c_j,\ArrayR{j}_0\bigr)
  \xrightarrow[\;\simeq\;]{\;\sigma_{\ArrayR{j}_\bullet,0,\partial c_j}\;}
  \Mol(\partial c_j)_0
  \;\simeq\;
  \partial\Mol_j^{\simeq}
\]
(\lk{section*.1722}{Theorem\nobreakspace 14.5.11\null \nobreakspace\textup{{\textup  {(i)}}\null }}, \lk{theorem.14.9.14}{Theorem\nobreakspace 14.9.14\null }, \lk{construction.15.4.1}{Construction\nobreakspace 15.4.1\null }, \lk{section*.2028}{Theorem\nobreakspace 15.4.2\null \nobreakspace\textup{{\textup  {(i)}}\null }}, \lk{section*.276}{Theorem\nobreakspace 3.2.3\null \nobreakspace\textup{{\textup  {(ii)}}\null }}).
\end{notation}

\begin{construction}[Ambient geometric cones]
\label{con:cdict-ambient-cone}
Let $1\leq j\leq n$, and let $t_{n,j}\colon\Gen_j(\ArrayR{n}_0)\xrightarrow{\simeq}\Gen_j(\ArrayR{j}_0)$ be the truncation equivalence (\lk{section*.1915}{Corollary\nobreakspace 14.9.17\null \nobreakspace\textup{{\textup  {(ii)}}\null }}).
The \emph{ambient geometric cone} $\Cone_{n,j}$ is the composite
\[
  \Cone_{n,j}\colon
  \partial\PastR{j}_0
  \xrightarrow{\;\Cone\;}\Gen_j\bigl(\ArrayR{j}_0\bigr)
  \xrightarrow[\;\simeq\;]{\;t_{n,j}^{-1}\;}\Gen_j\bigl(\ArrayR{n}_0\bigr)
\]
of the geometric cone of \lk{definition.15.3.17}{Definition\nobreakspace 15.3.17\null } and the inverse of $t_{n,j}$.
\end{construction}

\begin{proposition}[The geometric cone is the atom functor]
\label{prop:cdict-cone-atoms}
Let $1\leq j\leq n$.
The ambient geometric cone $\Cone_{n,j}$ (\lk{construction.16.1.4}{Construction\nobreakspace 16.1.4\null }) is inverse to $\partial\gamma\colon\Gen_j(\ArrayR{n}_0)\xrightarrow{\simeq}\partial\PastR{j}_0$ (\lk{notation.16.1.3}{Notation\nobreakspace 16.1.3\null }).
Under $\mol$ (\lk{theorem.15.4.2}{Theorem\nobreakspace 15.4.2\null }), $\partial\mol$ (\lk{notation.16.1.3}{Notation\nobreakspace 16.1.3\null }), and $\gamma\colon\Gen_j(\ArrayR{n}_0)\to\Map(c_j,\ArrayR{n}_0)\simeq\PastR{j}_0$ (\lk{corollary.16.1.2}{Corollary\nobreakspace 16.1.2\null }), the diagram
\[
  \dg{163}{296.4187pt}{32.58983pt}{31.6638pt}
\]
commutes in $\Spa$, where $\At\colon\partial\Mol_j^{\simeq}\to\Mol_j^{\simeq}$ is the atom functor of \lk{definition.3.3.1}{Definition\nobreakspace 3.3.1\null } and \lk{theorem.3.3.3}{Theorem\nobreakspace 3.3.3\null }.
\end{proposition}
\begin{proof}[prf:cdict-cone-atoms]
Truncation to $\ArrayR{j}_0$ yields equivalences
\[
  \Map\bigl(\partial c_j,\ArrayR{n}_0\bigr)\xrightarrow{\;\simeq\;}\Map\bigl(\partial c_j,\ArrayR{j}_0\bigr),
  \qquad
  \Gen_j\bigl(\ArrayR{n}_0\bigr)\xrightarrow{\;\simeq\;}\Gen_j\bigl(\ArrayR{j}_0\bigr)
\]
(\lk{section*.54}{Proposition\nobreakspace 1.1.24\null \nobreakspace\textup{{\textup  {(i)}}\null }} and \lk{section*.1914}{Corollary\nobreakspace 14.9.17\null \nobreakspace\textup{{\textup  {(i)}}\null }} for the first; \lk{corollary.14.9.17}{Corollary\nobreakspace 14.9.17\null } for the second).
The second map is $t_{n,j}$.
The $j$-generator map of $\ArrayR{n}_0$ is the top generator map of its $j$-truncation followed by the truncation counit (\lk{definition.2.1.8}{Definition\nobreakspace 2.1.8\null }, \lk{corollary.2.4.1}{Corollary\nobreakspace 2.4.1\null }).
Hence both equivalences commute with generator evaluation and with restriction along $\partial c_j\to c_j$.
By \lk{section*.1722}{Theorem\nobreakspace 14.5.11\null \nobreakspace\textup{{\textup  {(i)}}\null }} and \lk{theorem.14.9.14}{Theorem\nobreakspace 14.9.14\null }, the boundary map $\partial\gamma\colon\Gen_j(\ArrayR{j}_0)\to\Map(\partial c_j,\ArrayR{j}_0)$ identifies with
\[
  \partial\colon\Gen_j\bigl(\ArrayR{j}_0\bigr)\longrightarrow\partial\PastR{j}_0.
\]
By \lk{section*.2026}{Theorem\nobreakspace 15.3.18\null \nobreakspace\textup{{\textup  {(ii)}}\null }}, this map is an equivalence with inverse $\Cone$.

By \lk{theorem.16.1.1}{Theorem\nobreakspace 16.1.1\null }, the inert equivalence $\Psi_{\ArrayR{j}_\bullet,0}\colon\ArrayR{j}_0\xrightarrow{\simeq}\Univ{j}$ yields a commutative square of equivalences
\[
  \dg{164}{267.158pt}{29.04932pt}{29.98671pt}
\]
By \lk{section*.1155}{Corollary\nobreakspace 9.3.7\null \nobreakspace\textup{{\textup  {(i)}}\null }}, we have $\theta_0\circ(\Psi_{\ArrayR{j}_\bullet,0})_*\simeq\sigma_{\ArrayR{j}_\bullet,0}$, so under $\Map(c_j,\Univ{j})\simeq\Mol_j^{\simeq}$ and $\Map(\partial c_j,\Univ{j})\simeq\partial\Mol_j^{\simeq}$ (\lk{section*.1139}{Proposition\nobreakspace 9.2.11\null \nobreakspace\textup{{\textup  {(i)}}\null }}, \lk{section*.276}{Theorem\nobreakspace 3.2.3\null \nobreakspace\textup{{\textup  {(ii)}}\null }}), the right vertical arrow identifies with $\partial\mol$.
The inverse of the bottom horizontal arrow composed with $\gamma$ is $\At\colon\partial\Mol_j^{\simeq}\to\Mol_j^{\simeq}$ (\lk{theorem.3.3.3}{Theorem\nobreakspace 3.3.3\null }, \lk{proposition.3.3.4}{Proposition\nobreakspace 3.3.4\null }).
Inverting the horizontal arrows in the square therefore gives $\mol\circ\gamma\circ\Cone_{n,j}\simeq\At\circ\partial\mol$ after transport by $t_{n,j}$.
\end{proof}

\needspace{6\baselineskip}
\begin{corollary}[The universal inert classifier sends generators to geometric cones]
\label{cor:cdict-classifier-generators}
Let $n\geq0$, let $X\in\Cpd_n$ be a computad, and let $u_X\colon\Free X\inertto\ArrayR{n}_0$ be the unique inert classifying functor (\lk{corollary.2.7.6}{Corollary\nobreakspace 2.7.6\null }, \lk{theorem.16.1.1}{Theorem\nobreakspace 16.1.1\null }).
For every $1\leq j\leq n$, $\Gen_j(u_X)$ sends each $e\in\Gen_j(X)$ to the geometric $j$-atom (\lk{construction.16.1.4}{Construction\nobreakspace 16.1.4\null })
\[
  \Cone_{n,j}\bigl((u_X)_*(\partial\gamma(e))\bigr)\in\Gen_j\bigl(\ArrayR{n}_0\bigr)
\]
under the identification $\Map(\partial c_j,\ArrayR{n}_0)\simeq\partial\PastR{j}_0$ of \lk{proposition.16.1.5}{Proposition\nobreakspace 16.1.5\null }.
\end{corollary}
\begin{proof}[prf:cdict-classifier-generators]
Fix $1\leq j\leq n$.
By \lk{notation.2.6.4}{Notation\nobreakspace 2.6.4\null } and \lk{definition.2.1.2}{Definition\nobreakspace 2.1.2\null }, inertness of $u_X$ yields a commutative square
\[
  \dg{165}{289.71042pt}{31.0251pt}{30.54166pt}
\]
By \lk{proposition.16.1.5}{Proposition\nobreakspace 16.1.5\null }, the inverse of the right vertical equivalence is $\Cone_{n,j}$.
Hence $\Gen_j(u_X)\simeq\Cone_{n,j}\circ(u_X)_*\circ\partial\gamma$, sending each $e\in\Gen_j(X)$ to $\Cone_{n,j}((u_X)_*(\partial\gamma(e)))$.
\end{proof}

\begin{proposition}[Moduli of a shape]
\label{prop:cdict-dictionary}
For every $n\geq0$, $\mol\colon\PastR{n}\xrightarrow{\simeq}\Mol_n$ (\lk{theorem.15.4.2}{Theorem\nobreakspace 15.4.2\null }) induces on underlying spaces an equivalence
\[
  \PastR{n}_0\xrightarrow{\;\simeq\;}\Mol_n^{\simeq}\simeq\coprod_{[P]\in\pi_0\Mol_n^{\simeq}}B\!\Aut_{\Mol_n}(P).
\]
In particular, for every compact pasting diagram $Y\in\PastR{n}_0$, its path component in $\PastR{n}_0$ is equivalent to $B\!\Aut_{\Mol_n}(\mol Y)$, and its loop space at $Y$ is equivalent to $\Aut_{\Mol_n}(\mol Y)$:
\[
  \Omega_Y\PastR{n}_0\simeq\Aut_{\Mol_n}(\mol Y).
\]
\end{proposition}
\begin{proof}[prf:cdict-dictionary]
Taking degree-$0$ spaces of the complete Segal equivalence $\mol\colon\PastR{n}\xrightarrow{\simeq}\Mol_n$ (\lk{theorem.15.4.2}{Theorem\nobreakspace 15.4.2\null }) gives $\mol_0\colon\PastR{n}_0\xrightarrow{\simeq}\Mol_n^{\simeq}$.
Decomposing $\Mol_n^{\simeq}$ into its path components identifies the component of every $P\in\Mol_n^{\simeq}$ with $B\Omega_P(\Mol_n^{\simeq})\simeq B\!\Aut_{\Mol_n}(P)$, giving both displayed equivalences upon setting $P=\mol Y$ and taking loops at $Y$.
\end{proof}

\begin{example}[Compact diagrams on the line]
\label{ex:cdict-compact-line}
For $n=1$, \lk{theorem.15.4.2}{Theorem\nobreakspace 15.4.2\null } and \lk{corollary.3.3.21}{Corollary\nobreakspace 3.3.21\null } combine into equivalences of complete Segal spaces
\[
  \mol\colon\PastR{1}\xrightarrow{\;\simeq\;}\Mol_1\simeq\Delta^{\Act},
\]
and $\PastR{1}_0\simeq\Mol_1^{\simeq}\simeq\N$ is homotopy discrete.
Every compact pasting diagram $Y\in\Past(\FlagR{1})$ consists of a finite set of $m\geq0$ points in $\R$ separating $m+1$ open intervals (\lk{definition.13.6.2}{Definition\nobreakspace 13.6.2\null }).
The empty configuration $\ast\times\R$, with $m=0$, maps under $\mol$ to $\walkingid^*c_0\simeq[0]$ (\lk{section*.1724}{Theorem\nobreakspace 14.5.11\null \nobreakspace\textup{{\textup  {(iii)}}\null }}).
A single point ($m=1$) is a geometric $1$-atom (\lk{definition.14.7.2}{Definition\nobreakspace 14.7.2\null }), mapping to the unique $1$-atom $c_1\simeq[1]$ (\lk{proposition.16.1.5}{Proposition\nobreakspace 16.1.5\null }, \lk{corollary.3.3.21}{Corollary\nobreakspace 3.3.21\null }).
Let $m\geq2$, compress $\R$ to an open interval (\lk{notation.13.6.7}{Notation\nobreakspace 13.6.7\null }), and place one cut in each of the $m-1$ gaps of a configuration of $m$ points.
This gives a moving array in $\Mov^{\geq0}_{1,0}(m)$ (\lk{definition.14.4.2}{Definition\nobreakspace 14.4.2\null }) whose $m$ consecutive edges are one-point configurations and whose long edge, which forgets the cuts, is the given configuration (\lk{section*.1677}{Construction\nobreakspace 14.4.4\null \nobreakspace\textup{{\textup  {(2)}}\null }}).
Hence the configuration is the composite of $m$ one-point configurations in $\ArrayR{1}_0$ (\lk{construction.14.4.21}{Construction\nobreakspace 14.4.21\null }, \lk{theorem.14.5.11}{Theorem\nobreakspace 14.5.11\null }).
By naturality of the support comparison (\lk{section*.2028}{Theorem\nobreakspace 15.4.2\null \nobreakspace\textup{{\textup  {(i)}}\null }}), $\mol$ carries this composite to the composite of molecules (\lk{section*.277}{Theorem\nobreakspace 3.2.3\null \nobreakspace\textup{{\textup  {(iii)}}\null }}), which is $[1]\circ_0\cdots\circ_0[1]\simeq[m]$.
\end{example}

\begin{construction}[Geometric faces of compact pasting diagrams]
\label{con:cdict-geometric-faces}
For $0\leq r\leq m$ and $k\geq0$, write $\PastR[\geq r]{m}_k=\abs[\big]{\Past^{\geq r}(\FlagR{m}\times\DSt{k}\times\Delta^\bullet)}$ (\lk{construction.13.9.2}{Construction\nobreakspace 13.9.2\null }).
Let $n\geq1$, $0\leq j<n$, and $\epsilon\in\{-,+\}$.
The \emph{geometric face functor} $\partial_j^\epsilon\colon\PastR{n}\to\PastR{j}$ is the composite
\[
  \PastR{n}
  \xrightarrow{\;(-)_{\{j+1\}}^\epsilon\;}
  \PastR[\geq n-1-j]{n-1}
  \xleftarrow[\;\simeq\;]{\;-\times\R^{n-1-j}\;}
  \PastR{j},
\]
given by end restriction at $\epsilon x_{j+1}\to+\infty$ (\lk{definition.13.6.9}{Definition\nobreakspace 13.6.9\null }) followed by the inverse of the equivalence $-\times\R^{n-1-j}$ (\lk{corollary.14.3.11}{Corollary\nobreakspace 14.3.11\null }, \lk{proposition.13.8.17}{Proposition\nobreakspace 13.8.17\null }, \lk{corollary.13.9.4}{Corollary\nobreakspace 13.9.4\null }).
On individual diagrams, we represent this inverse by successive restriction to the negative ends of the coordinates $n,n-1,\ldots,j+2$.
\end{construction}

\begin{remark}[Iterated end restriction]
\label{rem:cdict-iterated-end-restriction}
On an individual diagram $Y\in\Past(\FlagR{n})$, the face $\partial_j^\epsilon(Y)$ of \lk{construction.16.1.9}{Construction\nobreakspace 16.1.9\null } equals the iterated end restriction $Y_{\{j+1,\ldots,n\}}^{(\epsilon,-,\ldots,-)}$ (\lk{section*.1516}{Lemma\nobreakspace 13.6.10\null \nobreakspace\textup{{\textup  {(iii)}}\null }}).
Thus \lk{construction.16.1.9}{Construction\nobreakspace 16.1.9\null } redefines $\partial_j^\epsilon$ for the tail-stripped $j$-dimensional face, whereas \lk{definition.13.6.9}{Definition\nobreakspace 13.6.9\null } and \lk{section*.1522}{Proposition\nobreakspace 13.7.4\null \nobreakspace\textup{{\textup  {(ii)}}\null }} wrote $\partial_j^\epsilon Y$ for the unstripped $(n-1)$-dimensional end restriction $Y_{\{j+1\}}^\epsilon$.
\end{remark}

\begin{proposition}[$\mol$ commutes with faces and units]
\label{prop:cdict-faces-units}
Let $n\geq1$.
Under the molecule equivalence $\mol\colon\PastR{n}\xrightarrow{\simeq}\Mol_n$ (\lk{theorem.15.4.2}{Theorem\nobreakspace 15.4.2\null }):
\begin{enumerate}[label=\textup{(\roman*)}]
  \item\ilb{item:cdict-faces-units-faces} For every $0\leq j<n$ and $\epsilon\in\{-,+\}$, the square
  \[
    \dg{166}{125.43622pt}{32.3115pt}{31.36838pt}
  \]
  commutes (\lk{construction.16.1.9}{Construction\nobreakspace 16.1.9\null }, \lk{definition.3.1.10}{Definition\nobreakspace 3.1.10\null }), compatibly with the incidences $(i,\epsilon)\leq(j,\epsilon')$ in $\Face_n$.
  On limits over $\Face_n^{\op}$, these squares induce an equivalence
  \[
    \partial\PastR{n}\xrightarrow{\;\simeq\;}\partial\Mol_n
  \]
  whose degree-$0$ component agrees with $\partial\mol$ of \lk{notation.16.1.3}{Notation\nobreakspace 16.1.3\null }.
  \item\ilb{item:cdict-faces-units-units} The square
  \[
    \dg{167}{146.3937pt}{30.94069pt}{30.94069pt}
  \]
  commutes (\lk{section*.278}{Theorem\nobreakspace 3.2.3\null \nobreakspace\textup{{\textup  {(iv)}}\null }}).
\end{enumerate}
\end{proposition}
\begin{proof}[prf:cdict-faces-units]
\emph{Assertion~\lk{section*.2038}{\textup{{\textup  {(i)}}\null }}.}
Fix $0\leq j<n$ and $\epsilon\in\{-,+\}$.
Consider the signed face $J=\{j+1,\ldots,n\}$ with signs $\underline\epsilon=(\epsilon,-,\ldots,-)$ in $\cF_n$.

\emph{Step~1: the face $(J,\underline\epsilon)$ is realized by the iterated collar-profile restriction.}
By \lk{notation.13.6.5}{Notation\nobreakspace 13.6.5\null } and \lk{lemma.14.5.4}{Lemma\nobreakspace 14.5.4\null }, the face $(J,\underline\epsilon)$ satisfies $r_J=0$ and $\operatorname{lead}_n^{\op}(J,\underline\epsilon)=(j,\epsilon)$.
By \lk{proposition.13.8.13}{Proposition\nobreakspace 13.8.13\null } and \lk{corollary.13.9.4}{Corollary\nobreakspace 13.9.4\null }, end restriction at $\epsilon x_{j+1}\to+\infty$ corresponds on normal families to the collar-profile restriction $\partial_{\{j+1\}}^\epsilon$ in coordinate $j+1$.
Put $t=n-1-j$.
Since $r_{\{j+1\}}=t$ at threshold $0$, this restriction takes values in $\Norm_{n-1,\bullet}^{\geq t}$ (\lk{notation.13.6.5}{Notation\nobreakspace 13.6.5\null }, \lk{section*.1542}{Proposition\nobreakspace 13.8.13\null \nobreakspace\textup{{\textup  {(ii)}}\null }}).
For every $1\leq s\leq t$, the slab insertion $\operatorname{Infl}_{j+s}\colon\Norm_{j+s-1,\bullet}^{\geq s-1}\to\Norm_{j+s,\bullet}^{\geq s}$ is an external simplicial homotopy equivalence with retraction $\partial_{\{j+s\}}^-$ (\lk{theorem.14.3.10}{Theorem\nobreakspace 14.3.10\null }).
After external realization, the composite
\[
  \partial_{\{j+1\}}^-\circ\cdots\circ\partial_{\{j+t\}}^-\colon
  \Norm_{n-1,\bullet}^{\geq t}\longrightarrow\Norm_{j,\bullet}
\]
is therefore inverse to $\operatorname{Infl}^t$, which models $-\times\R^t$ (\lk{corollary.14.3.11}{Corollary\nobreakspace 14.3.11\null }, \lk{corollary.13.9.4}{Corollary\nobreakspace 13.9.4\null }).
Its factors restrict to the negative ends of $x_{j+2},\ldots,x_n$ in the original coordinates, so
\[
  \partial_{\{j+1\}}^-\circ\cdots\circ\partial_{\{j+t\}}^-\circ\partial_{\{j+1\}}^\epsilon
  =\partial_J^{\underline\epsilon}
\]
by transitivity of collar profiles (\lk{section*.1542}{Proposition\nobreakspace 13.8.13\null \nobreakspace\textup{{\textup  {(ii)}}\null }}).
Hence $\partial_j^\epsilon\colon\PastR{n}\to\PastR{j}$ (\lk{construction.16.1.9}{Construction\nobreakspace 16.1.9\null }) is realized on normal models by the iterated collar-profile restriction $\partial_J^{\underline\epsilon}\colon\Norm_{n,\bullet}\to\Norm_{j,\bullet}$.

\emph{Step~2: its boundary-profile component is precomposition with $\sigma_j^\epsilon$.}
In coordinate $j+1$, the sign $-$ corresponds to vertex~$0$, that is $d_1$, and $+$ corresponds to vertex~$1$, that is $d_0$.
The $(J,\underline\epsilon)$-component of the boundary comparison of \lk{section*.1722}{Theorem\nobreakspace 14.5.11\null \nobreakspace\textup{{\textup  {(i)}}\null }} is the natural equivalence $\operatorname{nm}_n(J,\underline\epsilon)$ of \lk{section*.1719}{Proposition\nobreakspace 14.5.9\null \nobreakspace\textup{{\textup  {(i)}}\null }}.
By \lk{section*.1712}{Lemma\nobreakspace 14.5.3\null \nobreakspace\textup{{\textup  {(i)}}\null }} and \lk{lemma.14.5.4}{Lemma\nobreakspace 14.5.4\null }, projecting the boundary profile to its $(j,\epsilon)$-component matches restriction from $\ArrayR{n}_\bullet(1^n)$ to $\ArrayR{n}_\bullet(1^j0^{n-j})$.
By \lk{theorem.A.3.6}{Theorem\nobreakspace A.3.6\null }, this restriction is precomposition with $\sigma_j^\epsilon\colon c_j\to c_n$.

\emph{Step~3: the truncation identification $\Map(c_j,\ArrayR{n}_\bullet)\simeq\Map(c_j,\ArrayR{j}_\bullet)$.}
Consider the degreewise inert equivalence of \lk{section*.1914}{Corollary\nobreakspace 14.9.17\null \nobreakspace\textup{{\textup  {(i)}}\null }} and the truncation equivalence of \lk{corollary.9.2.20}{Corollary\nobreakspace 9.2.20\null }:
\[
  T_{n,j}\colon\ArrayR{j}_\bullet\xrightarrow{\;\simeq\;}(\ArrayR{n}_\bullet)_{\leq j},
  \qquad
  \operatorname{trunc}_{n,j}\colon(\UChain{n}{\bullet})_{\leq j}\xrightarrow{\;\simeq\;}\UChain{j}{\bullet}.
\]
By \lk{corollary.9.3.8}{Corollary\nobreakspace 9.3.8\null } and naturality of the classifier along $T_{n,j}$ (\lk{section*.1155}{Corollary\nobreakspace 9.3.7\null \nobreakspace\textup{{\textup  {(i)}}\null }}),
\[
  \operatorname{trunc}_{n,j}\circ\bigl(\Psi_{\ArrayR{n}_\bullet}\bigr)_{\leq j}\circ T_{n,j}
  \;\simeq\;
  \Psi_{(\ArrayR{n}_\bullet)_{\leq j}}\circ T_{n,j}
  \;\simeq\;
  \Psi_{\ArrayR{j}_\bullet}.
\]
Hence the equivalence
\[
\Map(c_j,\ArrayR{n}_\bullet)\simeq\Map(c_j,\ArrayR{j}_\bullet)
\]
commutes with $\sigma_{\ArrayR{n}_\bullet}$ and $\sigma_{\ArrayR{j}_\bullet}$ (\lk{section*.2028}{Theorem\nobreakspace 15.4.2\null \nobreakspace\textup{{\textup  {(i)}}\null }}).
For each $j+1\leq m\leq n$, let
\[
  \tau_m(-,0^{m-j-1})\colon\ArrayR{m-1}_\bullet(-,0^{m-j-1})\xrightarrow{\;\simeq\;}\ArrayR{m}_\bullet(-,0^{m-j})
\]
be the truncation equivalence of \lk{section*.1723}{Theorem\nobreakspace 14.5.11\null \nobreakspace\textup{{\textup  {(ii)}}\null }}.
By \lk{section*.1914}{Corollary\nobreakspace 14.9.17\null \nobreakspace\textup{{\textup  {(i)}}\null }}, $T_{n,j}$ is induced by the composite
\[
  \tau_n(-,0^{n-j-1})\circ\cdots\circ\tau_{j+2}(-,0)\circ\tau_{j+1}\colon\ArrayR{j}_\bullet\xrightarrow{\;\simeq\;}\ArrayR{n}_\bullet(-,0^{n-j}).
\]

\emph{Step~4: the commutative diagram.}
Applying \lk{proposition.14.5.12}{Proposition\nobreakspace 14.5.12\null } $n-j$ times, with $\delta=-$ in coordinates $n,\ldots,j+2$ and $\delta=\epsilon$ in coordinate $j+1$, gives
\[
  \operatorname{nm}_n(J,\underline\epsilon)
  \simeq\tau_n(1^j0^{n-j-1})\circ\cdots\circ\tau_{j+1}(1^j)\circ\varphi^{\geq0}_{j,\bullet}.
\]
Hence the left-hand square below commutes.
By \lk{section*.2028}{Theorem\nobreakspace 15.4.2\null \nobreakspace\textup{{\textup  {(i)}}\null }}, the equivalence
\[
  \sigma_{\ArrayR{n}_\bullet}\colon\Map\bigl(-,\ArrayR{n}_\bullet\bigr)\xrightarrow{\;\simeq\;}\Mol(-)_\bullet
\]
is natural in $\Free_n^{\op}$.
Evaluating this naturality at $\sigma_j^\epsilon\colon c_j\to c_n$ (\lk{definition.3.1.10}{Definition\nobreakspace 3.1.10\null }, \lk{lemma.3.1.9}{Lemma\nobreakspace 3.1.9\null }) makes the right-hand square commute in $\Fun(\Delta^{\op},\Spa)$:
\[
  \dg{168}{272.63pt}{32.53624pt}{34.42676pt}
\]

\emph{Step~5: compatibility with the incidences of $\Face_n$.}
The boundary comparison of \lk{section*.1722}{Theorem\nobreakspace 14.5.11\null \nobreakspace\textup{{\textup  {(i)}}\null }} is induced by the natural equivalence of \lk{section*.1719}{Proposition\nobreakspace 14.5.9\null \nobreakspace\textup{{\textup  {(i)}}\null }} on all of $\cF_n$ and passes to limits along $\operatorname{lead}_n^{\op}\colon\cF_n\to\Face_n^{\op}$ (\lk{section*.1712}{Lemma\nobreakspace 14.5.3\null \nobreakspace\textup{{\textup  {(i)}}\null }}, \lk{lemma.14.5.4}{Lemma\nobreakspace 14.5.4\null }).
We transport the diagram $(j,\epsilon')\mapsto\Map(c_j,\ArrayR{n}_\bullet)$ on $\Face_n^{\op}$ along the equivalences of Steps~1--4.
Let $(i,\epsilon)<(j,\epsilon')$ in $\Face_n$.
By the formula of Step~3, $T_{n,i}\simeq(T_{n,j})_{\leq i}\circ T_{j,i}$.
Hence Step~4 in dimension $j$ identifies the transition map from $(j,\epsilon')$ to $(i,\epsilon)$ with $\partial_i^\epsilon\colon\PastR{j}\to\PastR{i}$, and $\partial_i^\epsilon\circ\partial_j^{\epsilon'}\simeq\partial_i^\epsilon$ coherently in $\Face_n$.
Passing to limits over $\Face_n^{\op}$ yields the equivalence $\partial\PastR{n}\xrightarrow{\simeq}\partial\Mol_n$ (\lk{section*.276}{Theorem\nobreakspace 3.2.3\null \nobreakspace\textup{{\textup  {(ii)}}\null }}); in degree~$0$, because both maps are induced by the natural equivalence $\sigma_{\ArrayR{n}_\bullet,0}$ evaluated on $\partial c_n\simeq\colim_{\Face_n}c_i$, it agrees with $\partial\mol$ of \lk{notation.16.1.3}{Notation\nobreakspace 16.1.3\null }.

\emph{Assertion~\lk{section*.2039}{\textup{{\textup  {(ii)}}\null }}.}
By \lk{section*.1724}{Theorem\nobreakspace 14.5.11\null \nobreakspace\textup{{\textup  {(iii)}}\null }}, under \lk{theorem.14.5.11}{Theorem\nobreakspace 14.5.11\null }\lk{section*.1722}{\textup{{\textup  {(i)}}\null }}--\lk{section*.1723}{\textup{{\textup  {(ii)}}\null }}, the functor $-\times\R\colon\PastR{n-1}\to\PastR{n}$ corresponds to precomposition with $\walkingid\colon c_n\actto c_{n-1}$.
By naturality of $\sigma_{\ArrayR{n}_\bullet}$ (\lk{section*.2028}{Theorem\nobreakspace 15.4.2\null \nobreakspace\textup{{\textup  {(i)}}\null }}) and \lk{corollary.9.3.8}{Corollary\nobreakspace 9.3.8\null }, precomposition with $\walkingid$ corresponds under $\mol$ to $\walkingid^*\colon\Mol_{n-1}\hookrightarrow\Mol_n$ (\lk{section*.278}{Theorem\nobreakspace 3.2.3\null \nobreakspace\textup{{\textup  {(iv)}}\null }}).
\end{proof}

\begin{proposition}[Geometric globes are globes]
\label{prop:cdict-globes}
Let $n\geq0$.
For every $0\leq j\leq n$, the geometric globe $\GlobeR{j}{n}\in\Past(\FlagR{n})$ (\lk{definition.13.7.3}{Definition\nobreakspace 13.7.3\null }, \lk{proposition.13.7.4}{Proposition\nobreakspace 13.7.4\null }) satisfies
\[
  \mol\bigl(\GlobeR{j}{n}\bigr)\simeq(\walkingid^{n-j})^*c_j.
\]
In particular, $\mol(\GlobeR{n}{n})\simeq c_n$.
\end{proposition}
\begin{proof}[prf:cdict-globes]
By \lk{section*.1521}{Proposition\nobreakspace 13.7.4\null \nobreakspace\textup{{\textup  {(i)}}\null }}, $\GlobeR{j}{n}=\GlobeR{j}{j}\times\R^{n-j}$, so iterating \lk{section*.2039}{Proposition\nobreakspace 16.1.11\null \nobreakspace\textup{{\textup  {(ii)}}\null }} reduces the assertion to the case $j=n$.
We prove that case by induction on $n$; at $n=0$, \lk{lemma.3.1.18}{Lemma\nobreakspace 3.1.18\null } gives the assertion.

Let $n\geq1$ and assume the assertion in all smaller dimensions.
Put $E=\GlobeR{n}{n}$, and let $G_n=\widehat E\in\Norm_{n,0,0}$ be its closed-cube normal model on $D^n=[-1,1]^n$, so that $\operatorname{int}(G_n)=E$ (\lk{theorem.13.8.11}{Theorem\nobreakspace 13.8.11\null }).
The spatial-interior strata of $G_n$ are the origin and the lexicographic sign loci restricted to the open cube, and the coordinatewise compression of \lk{notation.13.6.7}{Notation\nobreakspace 13.6.7\null } preserves zero coordinates and their signs.
For every point $x$ of a nonzero such stratum and every $0<t\leq1$, the point $tx$ lies in the same stratum, and $tx\to0$ as $t\to0$.
Thus the origin is a spatial-interior $0$-stratum in the closure of every spatial-interior stratum of $G_n$.
By \lk{theorem.14.7.19}{Theorem\nobreakspace 14.7.19\null }\lk{section*.1782}{\textup{{\textup  {(i)}}\null }\nobreakspace \textup{{\textup  {(b)}}\null }} and~\lk{section*.1787}{\textup{{\textup  {(iii)}}\null }\nobreakspace \textup{{\textup  {(b)}}\null }}, applied with the transverse tree consisting of the single root $Q=D^n$, $E$ is a geometric $n$-atom.
Geometric $n$-atoms in ambient dimension $n$ form the top generator space (\lk{section*.1915}{Corollary\nobreakspace 14.9.17\null \nobreakspace\textup{{\textup  {(ii)}}\null }}), which the cone equivalence covers (\lk{section*.2026}{Theorem\nobreakspace 15.3.18\null \nobreakspace\textup{{\textup  {(ii)}}\null }}); the cone-atom comparison carries its image to the image of the atom functor (\lk{proposition.16.1.5}{Proposition\nobreakspace 16.1.5\null }).
Thus $P:=\mol(E)$ is an algebraic $n$-atom.

For every $0\leq a<n$ and $\epsilon\in\{-,+\}$, the unstripped end restriction of $E$ is $\GlobeR{a}{a}\times\R^{n-1-a}$ (\lk{section*.1522}{Proposition\nobreakspace 13.7.4\null \nobreakspace\textup{{\textup  {(ii)}}\null }}), so its geometric $a$-face is $\GlobeR{a}{a}$ (\lk{construction.16.1.9}{Construction\nobreakspace 16.1.9\null }).
By \lk{section*.2038}{Proposition\nobreakspace 16.1.11\null \nobreakspace\textup{{\textup  {(i)}}\null }} and the induction hypothesis,
\[
  \partial_a^\epsilon P\simeq\mol(\GlobeR{a}{a})\simeq c_a.
\]
The marked globe $c_a$ is initial in $\Mol_a$ (\lk{definition.3.1.1}{Definition\nobreakspace 3.1.1\null }), so the component $\mathcal C_a$ of $c_a$ in $\Mol_a^\simeq$ is contractible.
Globular face restriction carries $\mathcal C_a$ to the smaller globe components, so these components form a subdiagram of the face diagram, and by \lk{section*.276}{Theorem\nobreakspace 3.2.3\null \nobreakspace\textup{{\textup  {(ii)}}\null }} the subspace of boundary profiles with all faces in them is
\[
  \lim_{(a,\epsilon)\in\Face_n^{\op}}\mathcal C_a\simeq*.
\]
It contains both $\partial P$ and $\partial c_n$, so $\partial P\simeq\partial c_n$ in $\partial\Mol_n^{\simeq}$.
Since $P$ is an atom, \lk{corollary.3.3.6}{Corollary\nobreakspace 3.3.6\null }, \lk{theorem.3.3.3}{Theorem\nobreakspace 3.3.3\null }, and the atom pushout at the identity boundary map (\lk{definition.3.3.1}{Definition\nobreakspace 3.3.1\null }) give
\[
  P\simeq\At(\partial P)\simeq\At(\partial c_n)\simeq c_n.
\]
\end{proof}

\section{Labelled pasting diagrams and pasting computads}\label{sec:cdict-labelled-pasting}

Evaluating the universal array on computads expresses cells of free $(\infty,n)$-categories as colimits of labelled compact pasting diagrams (\lk{proposition.16.2.1}{Proposition\nobreakspace 16.2.1\null }).
It characterizes pasting computads by contractible labelling stabilizers (\lk{proposition.16.2.2}{Proposition\nobreakspace 16.2.2\null }) and identifies cells of free homotopy polygraphs with path components of labelled diagrams (\lk{corollary.16.2.4}{Corollary\nobreakspace 16.2.4\null }).
It also shows that an automorphism of a homotopy polygraph fixing a cell fixes every generator in the image of its support (\lk{corollary.16.2.5}{Corollary\nobreakspace 16.2.5\null }).

\begin{proposition}[Labelled pasting diagrams]
\label{prop:cdict-labelled-diagrams}
Let $n\geq0$ and let $X\in\Cpd_n$ be a computad.
Write $X(P)=\Map_{\Cpd_n}(\Gen P,X)$ for the labelling space of $P\in\Mol_n$ (\lk{notation.3.1.13}{Notation\nobreakspace 3.1.13\null }).
The following equivalences hold naturally in $X\in\Cpd_n$:
\begin{enumerate}[label=\textup{(\roman*)}]
  \item\ilb{item:cdict-labelled-diagrams-general} For every $D\in\Free_n$,
  \[
    \Map(D,\Free X)
    \simeq\colim_{f\in\Map(D,\ArrayR{n}_0)}X\bigl(\sigma_{\ArrayR{n}_\bullet,0}(f)\bigr).
  \]
  \item\ilb{item:cdict-labelled-diagrams-globes} For $D=c_n$,
  \[
    \Map(c_n,\Free X)
    \simeq\colim_{Y\in\PastR{n}_0}X(\mol Y)
    \simeq\coprod_{[Y]\in\pi_0\PastR{n}_0}X(\mol Y)_{h\Aut_{\Mol_n}(\mol Y)}.
  \]
\end{enumerate}
\end{proposition}
\begin{proof}[prf:cdict-labelled-diagrams]
By \lk{theorem.16.1.1}{Theorem\nobreakspace 16.1.1\null } and \lk{section*.2028}{Theorem\nobreakspace 15.4.2\null \nobreakspace\textup{{\textup  {(i)}}\null }}, for every $D\in\Free_n$ the triangle of equivalences
\[
  \dg{169}{253.62582pt}{33.17299pt}{27.35779pt}
\]
commutes in $\Spa$ because $\theta_0\circ(\Psi_{\ArrayR{n}_\bullet,0})_*\simeq\sigma_{\ArrayR{n}_\bullet,0}$ (\lk{section*.1155}{Corollary\nobreakspace 9.3.7\null \nobreakspace\textup{{\textup  {(i)}}\null }}), where $\theta_0$ is the equivalence of \lk{section*.1139}{Proposition\nobreakspace 9.2.11\null \nobreakspace\textup{{\textup  {(i)}}\null }}.
Transporting \lk{section*.269}{Proposition\nobreakspace 3.1.19\null \nobreakspace\textup{{\textup  {(i)}}\null }} along $\sigma_{\ArrayR{n}_\bullet,0}$ gives~\lk{section*.2042}{\textup{{\textup  {(i)}}\null }}.
Setting $D=c_n$ and transporting \lk{section*.270}{Proposition\nobreakspace 3.1.19\null \nobreakspace\textup{{\textup  {(ii)}}\null }} along $\mol_0\colon\PastR{n}_0\xrightarrow{\simeq}\Mol_n^{\simeq}$ (\lk{proposition.16.1.7}{Proposition\nobreakspace 16.1.7\null }) gives~\lk{section*.2043}{\textup{{\textup  {(ii)}}\null }}.
\end{proof}

The support and labelling formulas translate the pasting-computad criteria into statements about compact diagrams.

\begin{proposition}[Pasting computads are those whose labelled diagrams have contractible stabilizers]
\label{prop:cdict-pasting-criteria}
Let $n\geq0$ and let $X\in\Cpd_n$.
The following conditions are equivalent:
\begin{enumerate}[label=\textup{(\roman*)}]
  \item\ilb{item:cdict-pasting-criteria-computad} $X$ is a pasting $n$-computad (\lk{definition.6.1.1}{Definition\nobreakspace 6.1.1\null });
  \item\ilb{item:cdict-pasting-criteria-discrete} for every $0\leq k\leq n$, the space $\Map(c_k,\Free X)$ of $X$-labelled $k$-dimensional compact pasting diagrams is homotopy discrete;
  \item\ilb{item:cdict-pasting-criteria-stabilizers} for every $0\leq k\leq n$, every compact pasting diagram $Y\in\PastR{k}_0$, and every labelling $\ell\in X(\mol Y)$, the homotopy stabilizer
  \[
    \operatorname{Stab}(\ell)
    =\fib_\ell\Bigl(\Omega_Y\PastR{k}_0\xrightarrow{\;\cdot\ell\;}X(\mol Y)\Bigr)
  \]
  is contractible.
\end{enumerate}
\end{proposition}
\begin{proof}[prf:cdict-pasting-criteria]
By \lk{theorem.A.3.10}{Theorem\nobreakspace A.3.10\null }, condition~\lk{section*.2045}{\textup{{\textup  {(i)}}\null }} holds if and only if $\Free X$ is $0$-truncated.
Hence~\lk{section*.2045}{\textup{{\textup  {(i)}}\null }}$\;\Leftrightarrow\;$\lk{section*.2046}{\textup{{\textup  {(ii)}}\null }} is \lk{lemma.6.1.4}{Lemma\nobreakspace 6.1.4\null } for $C=\Free X$.
By \lk{proposition.16.1.7}{Proposition\nobreakspace 16.1.7\null }, $\mol_0\colon\PastR{k}_0\xrightarrow{\simeq}\Mol_k^{\simeq}$ induces $\Omega_Y\PastR{k}_0\simeq\Aut_{\Mol_k}(\mol Y)$ for every $Y\in\PastR{k}_0$.
Transporting \lk{theorem.6.1.12}{Theorem\nobreakspace 6.1.12\null }\lk{section*.546}{\textup{{\textup  {(i)}}\null }\nobreakspace \textup{{\textup  {(a)}}\null }}$\;\Leftrightarrow\;$\lk{section*.547}{\textup{{\textup  {(i)}}\null }\nobreakspace \textup{{\textup  {(b)}}\null }} across this equivalence (\lk{proposition.16.2.1}{Proposition\nobreakspace 16.2.1\null }) gives~\lk{section*.2045}{\textup{{\textup  {(i)}}\null }}$\;\Leftrightarrow\;$\lk{section*.2047}{\textup{{\textup  {(iii)}}\null }}.
\end{proof}

\begin{corollary}[Pasting-labellable shapes have contractible moduli]
\label{cor:cdict-labellable-components}
Let $n\geq0$, and let $Y\in\PastR{n}_0$ be a compact pasting diagram whose molecule $\mol Y\in\Mol_n$ is pasting-labellable (\lk{section*.586}{Definition\nobreakspace 6.3.1\null \nobreakspace\textup{{\textup  {(2)}}\null }}).
Then the path component of $Y$ in $\PastR{n}_0$ is contractible.
\end{corollary}
\begin{proof}[prf:cdict-labellable-components]
Because $\mol Y$ is pasting-labellable, \lk{theorem.6.3.5}{Theorem\nobreakspace 6.3.5\null } yields $\Aut_{\Mol_n}(\mol Y)\simeq\ast$.
By \lk{proposition.16.1.7}{Proposition\nobreakspace 16.1.7\null }, the path component of $Y$ in $\PastR{n}_0$ is equivalent to $B\!\Aut_{\Mol_n}(\mol Y)\simeq\ast$.
\end{proof}

\needspace{6\baselineskip}
\begin{corollary}[Cells of free polygraphs are path components of labelled pasting diagrams]
\label{cor:cdict-polygraph-cells}
Let $n\geq0$, and let $K\in\Pol_n^{\mathrm{htpy}}$ be a homotopy $n$-polygraph (\lk{definition.6.1.8}{Definition\nobreakspace 6.1.8\null }) with pasting computad lift $X\in\Cpd_n^{\mathrm{paste}}$ (\lk{section*.549}{Theorem\nobreakspace 6.1.12\null \nobreakspace\textup{{\textup  {(ii)}}\null }}).
Then there are equivalences
\[
  \colim_{Y\in\PastR{n}_0}X(\mol Y)
  \simeq\coprod_{[Y]\in\pi_0\PastR{n}_0}X(\mol Y)
  \simeq\Map\bigl(c_n,\Free_{\Pol_n}(K)\bigr).
\]
Consequently, the path components of the space of $X$-labelled compact pasting diagrams are in natural bijection with the $n$-cells of $\Free_{\Pol_n}(K)$.
\end{corollary}
\begin{proof}[prf:cdict-polygraph-cells]
Every $Y\in\PastR{n}_0$ with $X(\mol Y)\neq\varnothing$ has $\mol Y$ pasting-labellable, so \lk{theorem.6.3.5}{Theorem\nobreakspace 6.3.5\null } gives $\Aut_{\Mol_n}(\mol Y)\simeq\ast$.
Hence the canonical map $X(\mol Y)\to X(\mol Y)_{h\Aut_{\Mol_n}(\mol Y)}$ is an equivalence in \lk{section*.2043}{Proposition\nobreakspace 16.2.1\null \nobreakspace\textup{{\textup  {(ii)}}\null }}.
Combining this with $\Free X\simeq\Free_{\Pol_n}(K)$ (\lk{section*.549}{Theorem\nobreakspace 6.1.12\null \nobreakspace\textup{{\textup  {(ii)}}\null }}) and \lk{theorem.A.3.10}{Theorem\nobreakspace A.3.10\null } yields the displayed equivalences.
Taking $\pi_0$ of the displayed equivalences gives the asserted natural bijection between the path components of the space of $X$-labelled compact pasting diagrams and the $n$-cells of $\Free_{\Pol_n}(K)$.
\end{proof}

\begin{corollary}[Automorphisms fixing a cell fix its support]
\label{cor:cdict-cell-fixing-automorphisms}
Let $n\geq0$ and let $K\in\Pol_n^{\mathrm{htpy}}$ be a homotopy $n$-polygraph (\lk{definition.6.1.8}{Definition\nobreakspace 6.1.8\null }).
If $\sigma\in\Aut_{\Pol_n}(K)$ fixes an $n$-cell $y$ of $\Free_{\Pol_n}(K)$ under $\Free_{\Pol_n}(\sigma)$, then for every $0\leq k\leq n$, $\sigma$ fixes every generator in the image of $\pi_0\Gen_k(\Supp y)\to E_k(K)$.
\end{corollary}
\begin{proof}[prf:cdict-cell-fixing-automorphisms]
Let $X\in\Cpd_n^{\mathrm{paste}}$ be the pasting computad lift of $K$ and lift $\sigma$ to $\tilde\sigma\in\Aut_{\Cpd_n}(X)$ by \lk{section*.549}{Theorem\nobreakspace 6.1.12\null \nobreakspace\textup{{\textup  {(ii)}}\null }}.
Let $g\in X(P)$ be the label of $y$ on its support $P=\Supp(y)$.
In the factorization model of \lk{lemma.3.1.15}{Lemma\nobreakspace 3.1.15\null }, postcomposition by $\Free(\tilde\sigma)$ fixes the active factor and sends the inert factor $\Free(g)$ to $\Free(\tilde\sigma g)$.
Thus the labelled-cell decomposition of \lk{proposition.16.2.1}{Proposition\nobreakspace 16.2.1\null } identifies the action of $\sigma$ on $y$ with postcomposition by $\tilde\sigma$ on $X(P)$.
Since $P$ is pasting-labellable, \lk{theorem.6.3.5}{Theorem\nobreakspace 6.3.5\null } makes $X(P)\to X(P)_{h\Aut_{\Mol_n}(P)}$ an equivalence; because $\sigma$ fixes $y$, we obtain $\tilde\sigma g\simeq g$ in $X(P)$.
For every $0\leq k\leq n$, the isomorphism $X^{\mathrm{str}}\cong K$ induces a bijection $\pi_0\Gen_k(X)\cong E_k(K)$ that intertwines $\pi_0\Gen_k(\tilde\sigma)$ with $E_k(\sigma)$ (\lk{section*.549}{Theorem\nobreakspace 6.1.12\null \nobreakspace\textup{{\textup  {(ii)}}\null }}).
Applying $\pi_0\Gen_k$ to $\tilde\sigma g\simeq g$ therefore shows that $\sigma$ fixes every generator in the image of $\pi_0\Gen_k(P)\to E_k(K)$.
\end{proof}

\section{Duality is reflection}\label{sec:cdict-duality}

Coordinate reflections act on compact pasting diagrams (\lk{lemma.16.3.2}{Lemma\nobreakspace 16.3.2\null }).
Under $\mol$ they become the cell-reversal dualities of molecules, as \lk{chapter.23}{Chapter\nobreakspace 23\null } proves (\lk{corollary.23.2.16}{Corollary\nobreakspace 23.2.16\null }).

\begin{definition}[Coordinate reflections]
\label{def:cdict-reflection}
Let $n\geq0$ and put $G=(\Z/2)^n$, identified with the power set of $\{1,\ldots,n\}$ under symmetric difference $\triangle$.
For $S\subseteq\{1,\ldots,n\}$, let $r_S\colon\R^n\to\R^n$ be the linear involution negating $x_j$ for $j\in S$ and fixing $x_i$ for $i\notin S$, and write $r_j=r_{\{j\}}$ for $1\leq j\leq n$.
\end{definition}

\begin{lemma}[Reflections preserve compact pasting families]
\label{lem:cdict-reflection-action}
For $n\geq0$, coordinate reflections (\lk{definition.16.3.1}{Definition\nobreakspace 16.3.1\null }) define a strict $(\Z/2)^n$-action on
\[
  \Past(\FlagR{n}\times\DSt{\bullet}\times\Delta^\bullet)
\]
and hence on $\PastR{n}$.
For $n\geq1$, $0\leq t\leq n$, $k\geq0$, and a parameter polytope $P$, reflection of $D^n$ preserves $\Norm^{\geq t}_{n,k}(P)$.
For every directed or external base change $g$, we have $r_S\circ g^*=g^*\circ r_S$, and the normal-model bijection of \lk{theorem.13.8.11}{Theorem\nobreakspace 13.8.11\null } is $(\Z/2)^n$-equivariant.
\end{lemma}
\begin{proof}[prf:cdict-reflection-action]
For $n=0$, the only reflection is the identity.
Let $n\geq1$.
Every $r_S$ preserves the coordinate flag $\FlagR{n}$.
Since $r_S$ is an involution, pushing forward along $r_S\times\id_B$ is pulling back along the same map.
A flagged-stratified family over $B$ is a substratification of $\R^n\times B$ (\lk{corollary.13.4.44}{Corollary\nobreakspace 13.4.44\null }), so this operation preserves $\PLStrat$ (\lk{section*.1383}{Lemma\nobreakspace 13.3.3\null \nobreakspace\textup{{\textup  {(iii)}}\null }}) and flagged-stratified families (\lk{proposition.13.5.3}{Proposition\nobreakspace 13.5.3\null }, \lk{section*.1477}{Lemma\nobreakspace 13.5.4\null \nobreakspace\textup{{\textup  {(ii)}}\null }}).
It also preserves the end-radius and dimension-threshold conditions (\lk{definition.13.6.2}{Definition\nobreakspace 13.6.2\null }).
The group laws are
\[
  r_S\circ r_T=r_{S\triangle T},
  \qquad
  r_\varnothing=\id.
\]
For every base change $g\colon B'\to B$, we have
\[
  (r_S\times\id_B)\circ(\id_{\R^n}\times g)
  =(\id_{\R^n}\times g)\circ(r_S\times\id_{B'}).
\]
These identities give the strict action and the base-change equation $r_S\circ g^*=g^*\circ r_S$.
Coordinate reflection preserves the cubical faces and their collars.
The odd compression $\varrho^n\colon\R^n\xrightarrow{\cong}\mathring D^n$ (\lk{notation.13.6.7}{Notation\nobreakspace 13.6.7\null }) satisfies $\varrho^n\circ r_S=r_S\circ\varrho^n$; hence the normal-model bijection $\operatorname{int}$ of \lk{definition.13.8.4}{Definition\nobreakspace 13.8.4\null } and \lk{theorem.13.8.11}{Theorem\nobreakspace 13.8.11\null } is $(\Z/2)^n$-equivariant.
\end{proof}

\section{Geometry of the strata}\label{sec:cdict-strata-geometry}

The strata of a compact pasting diagram are PL manifolds with local coordinates given by the tail projections.
There are finitely many strata, and the one-dimensional strata are open intervals (\lk{proposition.16.4.1}{Proposition\nobreakspace 16.4.1\null }).

\begin{proposition}[Strata are PL manifolds \'etale over their tail coordinates]
\label{prop:cdict-strata-geometry}
Let $n\geq0$, let $Y\in\Past(\FlagR{n})$, and let $0\leq c\leq n$; if $n\geq1$, let $R>0$ be an end radius of $Y$ (\lk{definition.13.6.2}{Definition\nobreakspace 13.6.2\null }).
Write $\Str^c(Y)$ as in \lk{notation.13.7.2}{Notation\nobreakspace 13.7.2\null }.
\begin{enumerate}[label=\textup{(\roman*)}]
  \item\ilb{item:cdict-strata-geometry-manifolds} $\Str^c(Y)$ is a PL $(n-c)$-manifold without boundary, and $\last_{n-c}\colon\Str^c(Y)\to\R^{n-c}$ is a local PL homeomorphism.
  \item\ilb{item:cdict-strata-geometry-bounded-finite} If $n\geq1$, then $\Str^c(Y)\subseteq[-R,R]^c\times\R^{n-c}$.
  For every $n\geq0$, $\Str^c(Y)$ has finitely many connected components; in particular, $\Str^n(Y)$ is finite.
  \item\ilb{item:cdict-strata-geometry-intervals} For $n\geq1$, the coordinate $x_n$ carries every connected component of $\Str^{n-1}(Y)$ by a PL homeomorphism onto an open interval in $\R$.
\end{enumerate}
\end{proposition}
\begin{proof}[prf:cdict-strata-geometry]
If $n=0$, then $c=0$ and $Y=\Str^0(Y)=\R^0$ is a point; assertions~\lk{section*.2053}{\textup{{\textup  {(i)}}\null }} and~\lk{section*.2054}{\textup{{\textup  {(ii)}}\null }} hold for a point, and~\lk{section*.2055}{\textup{{\textup  {(iii)}}\null }} concerns only $n\geq1$.
Assume now that $n\geq1$, and let $\widehat Y\in\Norm_{n,0,0}$ be the closed-cube extension of $Y$ on $D^n=[-1,1]^n$ (\lk{theorem.13.8.11}{Theorem\nobreakspace 13.8.11\null }), so $\varrho^{-n}\colon\mathring D^n\xrightarrow{\cong}\R^n$ (\lk{notation.13.6.7}{Notation\nobreakspace 13.6.7\null }, \lk{definition.13.8.4}{Definition\nobreakspace 13.8.4\null }) carries the open-cube strata of $\widehat Y$ onto the strata of $Y$.

\emph{Assertion~\lk{section*.2053}{\textup{{\textup  {(i)}}\null }}.}
Let $x$ be a point of a codimension-$c$ stratum $S$ of $Y$.
By \lk{corollary.13.4.44}{Corollary\nobreakspace 13.4.44\null }, $Y$ admits a row chart at $x$ over the one-point base, and its spatial dimension is $\dim S=n-c$ (\lk{lemma.13.2.17}{Lemma\nobreakspace 13.2.17\null }).
This is a PL homeomorphism $\varphi\colon V\times\Cone(L)\xrightarrow{\cong}Y|_W$ with $V\subseteq\R^{n-c}$ open and $L$ compact, $\last_{n-c}\circ\varphi=\pr_V$, and $\varphi(V\times\{0\})=S\cap W$ (\lk{definition.13.2.16}{Definition\nobreakspace 13.2.16\null }, \lk{definition.11.2.44}{Definition\nobreakspace 11.2.44\null }).
Hence $S$ is a connected PL $(n-c)$-manifold without boundary on which $\last_{n-c}$ is a local PL homeomorphism.
Distinct equal-dimensional strata are mutually separated by the frontier property (\lk{section*.1297}{Proposition\nobreakspace 11.2.31\null \nobreakspace\textup{{\textup  {(ii)}}\null }}).

\emph{Assertion~\lk{section*.2054}{\textup{{\textup  {(ii)}}\null }}.}
If $x\in\Str^c(Y)$ satisfied $\epsilon x_j>R$ for some $1\leq j\leq c$ and $\epsilon\in\{-,+\}$, then translation invariance on $\{\epsilon x_j>R\}$ (\lk{definition.13.6.2}{Definition\nobreakspace 13.6.2\null }) would place $\{x+t\epsilon e_j:t\geq0\}$ in the same stratum of $\Str^c(Y)$, contradicting local injectivity of $\last_{n-c}$ in~\lk{section*.2053}{\textup{{\textup  {(i)}}\null }}.
Thus $\Str^c(Y)\subseteq[-R,R]^c\times\R^{n-c}$.
The strata of $\widehat Y$ form a locally finite family (\lk{section*.1297}{Proposition\nobreakspace 11.2.31\null \nobreakspace\textup{{\textup  {(ii)}}\null }}), which is finite because $D^n$ is compact.
Since $\varrho^{-n}$ carries those in the open cube onto the strata of $Y$, $\Str^c(Y)$ has finitely many connected components.
In particular, $\Str^n(Y)$ is a finite union of $0$-dimensional connected manifolds, hence finite.

\emph{Assertion~\lk{section*.2055}{\textup{{\textup  {(iii)}}\null }}.}
Let $c=n-1$, let $S$ be a connected component of $\Str^{n-1}(Y)$, and put $\widehat S=\varrho^n(S)\subseteq\mathring D^n$ with compact closure $K=\overline{\widehat S}\subseteq D^n$ and frontier $L=K\setminus\widehat S$.
Since $x_n\colon S\to\R$ is a local PL homeomorphism (\lk{section*.2053}{\textup{{\textup  {(i)}}\null }}), $x_n(S)$ is open in $\R$ and therefore $S$ is noncompact, so $L\neq\varnothing$.
Choose a finite triangulation of $\widehat Y$ in which $K$ and $L$ are subcomplexes (\lk{proposition.A.11.8}{Proposition\nobreakspace A.11.8\null }, \lk{definition.11.2.11}{Definition\nobreakspace 11.2.11\null }).
By \lk{section*.1297}{Proposition\nobreakspace 11.2.31\null \nobreakspace\textup{{\textup  {(ii)}}\null }}, the strata of $\widehat Y$ in $L$ have dimension $0$, so $L$ consists of vertices of the finite graph $K$.
Every other vertex of $K$ has degree~$2$, because $\widehat S=K\setminus L$ is a $1$-manifold without boundary.
Split each vertex of $L$ into one endpoint for every incident edge.
The complement of these endpoints in the resulting finite graph is $\widehat S$, which is connected and noncompact.
Hence this graph, whose vertices have degree $1$ or $2$, is an arc with the split endpoints as its two ends, and $\widehat S$ is PL homeomorphic to $(-1,1)$, hence to $\R$ (\lk{notation.13.6.7}{Notation\nobreakspace 13.6.7\null }).
Under a PL homeomorphism $\varphi\colon\R\xrightarrow{\cong}S$, the locally injective map $x_n\circ\varphi\colon\R\to\R$ (\lk{section*.2053}{\textup{{\textup  {(i)}}\null }}) has no local extremum, so it is strictly monotone and therefore a PL homeomorphism onto an open interval in $\R$.
\end{proof}

\endgroup 
\begingroup 
\nn{}

\chapter{Nested boxes and the Nested Box Theorem}\label{chap:nbox}

The Nested Box Theorem (\lk{theorem.17.3.20}{Theorem\nobreakspace 17.3.20\null }) gives an equivalence of double $\infty$-categories
\[
  \Xi_n\colon\NestR{n}\xrightarrow{\ \simeq\ }\Nest_n.
\]
For $n=0$ both sides are terminal.
For $n\geq1$, $\NestR{n}[a,b]$ is the space of chains $B_0\boxin\cdots\boxin B_b$ of boxes in $\R^n$ together with a normal family on $B_b$ over $\DSt{a}$ in which $B_0,\ldots,B_{b-1}$ are collared (\lk{definition.17.1.21}{Definition\nobreakspace 17.1.21\null }).
In nesting degree~$0$, $\Xi_n$ is the Compact Moduli equivalence $\mol\colon\PastR{n}_\bullet\xrightarrow{\simeq}(\Mol_n)_\bullet$ (\lk{theorem.15.4.2}{Theorem\nobreakspace 15.4.2\null }).
Passing to staircases identifies the box staircase with $\Mol_n^+$:
\[
  \Stair(\Xi_n)\colon\Stair(\NestR{n})\xrightarrow{\ \simeq\ }\Mol_n^+
\]
(\lk{corollary.17.3.23}{Corollary\nobreakspace 17.3.23\null }).
For $n\geq1$ the proof rests on the free generation of the cluster arrays $\Array^{\mathrm{cl}}(\FlagR{n})[a,k]$ by geometric atoms together with $\NestR{n}[a,k]$ (\lk{theorem.17.2.41}{Theorem\nobreakspace 17.2.41\null }).
For $n\geq1$, every inert morphism $X\inertto Y$ of $\Stair(\NestR{n})$ is equivalent over $Y$ to the composite of a box zoom $\BZoom_{Y',B}\colon Y'_B\inertto Y'$, for a box $B$ collared in $Y'$, with an equivalence $Y'\xrightarrow{\simeq}Y$ (\lk{proposition.17.4.3}{Proposition\nobreakspace 17.4.3\null }).
The equivalence $\Stair(\Xi_n)$ carries box zooms to inert morphisms of $\Mol_n^+$.
\lk{theorem.19.6.1}{Theorem\nobreakspace 19.6.1\null } uses this description.

This chapter relies on \lk{section.A.1}{Section\nobreakspace A.1\null }, \lk{section.A.2}{Section\nobreakspace A.2\null }, \lk{section.A.3}{Section\nobreakspace A.3\null }, \lk{section.A.4}{Section\nobreakspace A.4\null }, \lk{section.A.9}{Section\nobreakspace A.9\null }, and \lk{section.A.11}{Section\nobreakspace A.11\null } of the literature appendix.

\section{Nested boxes}\label{sec:emod-nested-boxes}

This section defines collared boxes, moving box chains, the nested-box simplicial sets $\sNest_{a,b}$, outward collar continuation, and the nesting Segal and right-unit structure of $\NestR{n}$.

\begin{definition}[Boxes]
\label{def:emod-boxes}
Let $n\geq1$.
A \emph{box} in $\R^n$ is a closed coordinate box
\[
  B=\prod_{i=1}^n[\ell_i^-,\ell_i^+]\subseteq\R^n
\]
with $\ell_i^-<\ell_i^+$ for every $1\leq i\leq n$.
For boxes $B=\prod_{i=1}^n[\ell_i^-,\ell_i^+]$ and $B'=\prod_{i=1}^n[\ell_i'^-,\ell_i'^+]$, write $B\boxin B'$ when $\ell_i'^-<\ell_i^-<\ell_i^+<\ell_i'^+$ for every $1\leq i\leq n$.
\end{definition}

\begin{notation}[Clamping, centred cubes and inflated boxes]
\label{not:emod-boxes}
Let $n\geq1$, and let $B=\prod_{i=1}^n[\ell_i^-,\ell_i^+]$ be a box (\lk{definition.17.1.1}{Definition\nobreakspace 17.1.1\null }).
Write $\clamp_B\colon\R^n\to B$ for coordinatewise clamping onto $B$.
For $m>0$, write $D_m=[-m,m]^n$; thus $D_1=D^n$.
For $r>-\tfrac12\min_{1\leq i\leq n}(\ell_i^+-\ell_i^-)$, write
\[
  B^{+r}=\prod_{i=1}^n[\ell_i^--r,\ell_i^++r].
\]
\end{notation}

\begin{notation}[Symbol conventions for this chapter]
\label{not:emod-symbols}
Throughout this chapter, $b\geq0$ denotes the nesting degree, $\operatorname{ext}$ denotes outward collar continuation, $\clamp_B$ and $\clamp_{\angles{B}}$ denote coordinatewise clamping, $W_{J,\eta}^\epsilon(B)$ denotes a face collar of a box, $\sNest_{a,b}$ (and its decorated variants) denotes a nested-box simplicial set, and $\BZoom_{Y,B}$ denotes a box zoom.
We use the normal families $\Norm_{n,k}(P)$ and boundary profiles $\ProfOp_{n,k}(P)$ (\lk{definition.13.8.7}{Definition\nobreakspace 13.8.7\null }, \lk{definition.13.8.14}{Definition\nobreakspace 13.8.14\null }), the normal radial families $\Rad_{n,k}(\Delta^p\times K)$ (\lk{definition.15.1.8}{Definition\nobreakspace 15.1.8\null }), the moving normal arrays $\Mov^{\geq r}_{n,k}(m)$ (\lk{definition.14.4.2}{Definition\nobreakspace 14.4.2\null }), the truncated directed masses $\Trunc_h(T)$ for $0\leq h\leq1$, and the normalized samples $\samp_h(q)$ for $0<h\leq1$ (\lk{notation.11.1.32}{Notation\nobreakspace 11.1.32\null }).
\end{notation}

\begin{definition}[Face collars of a box and $J$-invariance]
\label{def:emod-face-collars}
Let $n\geq1$, and let $B=\prod_{i=1}^n[\ell_i^-,\ell_i^+]$ be a box (\lk{definition.17.1.1}{Definition\nobreakspace 17.1.1\null }).
A \emph{face} of $B$ is a pair $(J,\epsilon)\in\cF_n$ with $\varnothing\neq J\subseteq\{1,\ldots,n\}$ and $\epsilon\in\{-,+\}^J$.
Its \emph{collar of width} $\eta>0$ is
\[
  W_{J,\eta}^\epsilon(B)=\bigl\{x\in\R^n:\ \abs{x_j-\ell_j^{\epsilon_j}}<\eta\ \text{for }j\in J,\ \ \ell_m^-<x_m<\ell_m^+\ \text{for }m\notin J\bigr\}.
\]
For $B=D_1$ and $\eta<1/4$, this is the set $U_J^\epsilon(I_\eta,\eta)$ (with $I_\eta=(1-\eta,1+\eta)$) of \lk{definition.13.11.14}{Definition\nobreakspace 13.11.14\null }.
For a topological space $X$ and a partition $H$ of a subset of $\R^n\times X$ containing $B\times X$, write $H\|_B$ for the partition of $B\times X$ whose members are those of the restrictions $H|_{\sigma\times X}$ to the relatively open faces $\sigma$ of $B$, including $\operatorname{int}(B)$ (\lk{definition.13.2.9}{Definition\nobreakspace 13.2.9\null }).
For a subset $W\subseteq\R^n$ and a partition $H$ of a subset of $\R^n\times X$ containing $W\times X$, we say that $H$ is \emph{$J$-invariant on $W\times X$} if $H|_{W\times X}$ is invariant under translation in every $x_j$ with $j\in J$.
\end{definition}

\begin{definition}[Normal families on a box]
\label{def:emod-box-normal-family}
Let $n\geq1$ and $a\geq0$, let $P$ be a parameter polytope (\lk{definition.11.2.39}{Definition\nobreakspace 11.2.39\null }), put $X=\DSt{a}\times P$, and let $B'=\prod_{i=1}^n[\ell_i^-,\ell_i^+]$ be a box (\lk{definition.17.1.1}{Definition\nobreakspace 17.1.1\null }).
A \emph{normal family on the box} $B'$ over $X$ is the transport $F$ of an element of $\Norm_{n,a}(P)$ (\lk{definition.13.8.7}{Definition\nobreakspace 13.8.7\null }) along the coordinatewise increasing affine homeomorphism $D^n\xrightarrow{\cong}B'$.
Write $F^\circ=F|_{\operatorname{int}(B')\times X}$.
For $(J,\epsilon)\in\cF_n$, the \emph{collar profile} $F_J^\epsilon$ is the component pullback of $F$ to $p_J(B')\times X$ along the insertion of $x_j=\ell_j^{\epsilon_j}$ for $j\in J$ (\lk{section*.1503}{Notation\nobreakspace 13.6.1\null \nobreakspace\textup{{\textup  {(1)}}\null }}, \lk{definition.13.2.9}{Definition\nobreakspace 13.2.9\null }).
A number $0<\delta\leq\min_{1\leq i\leq n}(\ell_i^+-\ell_i^-)$ is a \emph{collar width} of $F$ if, for every $1\leq i\leq n$ and every $\epsilon\in\{-,+\}$, the component pullback of $F$ along the insertion of $x_i=\ell_i^\epsilon-\epsilon w$ equals
\[
  F_{\{i\}}^\epsilon\times\bigl\{\{0\},(0,\delta)\bigr\}
  \qquad\text{on }p_{\{i\}}(B')\times[0,\delta)\times X.
\]
\end{definition}

\begin{definition}[Collared boxes]
\label{def:emod-collared-box}
Let $n\geq1$ and $a\geq0$, let $P$ be a parameter polytope (\lk{definition.11.2.39}{Definition\nobreakspace 11.2.39\null }), and let $E$ be a normal family on a box $B'$ over $\DSt{a}\times P$ (\lk{definition.17.1.5}{Definition\nobreakspace 17.1.5\null }).
We use \lk{notation.17.1.2}{Notation\nobreakspace 17.1.2\null } and \lk{definition.17.1.4}{Definition\nobreakspace 17.1.4\null }.
A box $B\boxin B'$ is \emph{collared} in $E$ \emph{with width} $\eta>0$ if $B^{+\eta}\subseteq\operatorname{int}(B')$ and, for every face $(J,\epsilon)\in\cF_n$, the partition $E$ is $J$-invariant on $W_{J,\eta}^\epsilon(B)\times\DSt{a}\times P$; we also call $\eta$ a \emph{two-sided normal collar width} of $B$ in $E$.
The box $B$ is \emph{collared} in $E$ if it is collared in $E$ with some width $\eta>0$.
For a subset $Q\subseteq\DSt{a}\times P$, the box $B$ is \emph{collared in $E$ over $Q$} (with width $\eta$) if the same condition holds with $W_{J,\eta}^\epsilon(B)\times Q$ in place of $W_{J,\eta}^\epsilon(B)\times\DSt{a}\times P$.
For a flagged-stratified family $E$ over $\DSt{a}\times P$ (\lk{definition.13.2.25}{Definition\nobreakspace 13.2.25\null }), such as a compact pasting family or an escape family (\lk{definition.13.6.2}{Definition\nobreakspace 13.6.2\null }, \lk{definition.13.6.4}{Definition\nobreakspace 13.6.4\null }), we put $B'=\R^n$ and drop the condition $B^{+\eta}\subseteq\operatorname{int}(B')$.
\end{definition}

\begin{lemma}[Collar invariance is tested on coordinate segments]
\label{lem:emod-collar-invariance-segments}
Let $n\geq1$, let $X$ be a topological space, let $(J,\epsilon)\in\cF_n$ be a face, let $\eta>0$, let $C$ be a box, and put $W=W_{J,\eta}^\epsilon(C)$ (\lk{definition.17.1.4}{Definition\nobreakspace 17.1.4\null }).
\begin{enumerate}[label=\textup{(\roman*)}]
  \item\ilb{item:emod-coordinatewise-collar-transport-translation-invariant-partitions-regions}
    Let $H$ be a partition of a subset of $\R^n\times X$ containing $W\times X$.
    Then $H$ is $J$-invariant on $W\times X$ if and only if, for every $t\in X$ and every $j\in J$, every segment in direction $x_j$ contained in $W\times\{t\}$ lies in one member of $H$.
  \item\ilb{item:emod-coordinatewise-collar-transport-invariance-depends-local-agreement}
    Let $H$ and $H'$ be partitions of subsets of $\R^n\times X$, and let $U$ be a subset of both domains with $W\times X\subseteq U$ and $H|_U=H'|_U$.
    Then $H$ is $J$-invariant on $W\times X$ if and only if $H'$ is $J$-invariant on $W\times X$.
\end{enumerate}
\end{lemma}
\begin{proof}[prf:emod-collar-invariance-segments]
\emph{Assertion~\lk{section*.2057}{\textup{{\textup  {(i)}}\null }}.}
The members of $H|_{W\times X}$ are the connected components of the nonempty sets $A\cap(W\times X)$ with $A\in H$ (\lk{definition.13.2.9}{Definition\nobreakspace 13.2.9\null }).
Let $(x,t)$ and $(x+\tau e_j,t)$ be points of $W\times X$ with $j\in J$.
Because $W$ is a product of intervals, the segment joining them lies in $W\times\{t\}$.
If $H$ is $J$-invariant on $W\times X$, then every point of this segment lies in the member of $H|_{W\times X}$ containing $(x,t)$, which lies in one member of $H$.
Conversely, if the segment lies in one member $A$ of $H$, then it is a connected subset of $A\cap(W\times X)$, so its endpoints lie in one member of $H|_{W\times X}$.

\emph{Assertion~\lk{section*.2058}{\textup{{\textup  {(ii)}}\null }}.}
Let $t\in X$ and $j\in J$, and let $\sigma$ be a segment in direction $x_j$ contained in $W\times\{t\}$.
The members of $H|_U$ are the connected components of the sets $A\cap U$ with $A\in H$ (\lk{definition.13.2.9}{Definition\nobreakspace 13.2.9\null }).
Since $\sigma\subseteq U$ is connected, $\sigma$ lies in one member of $H$ if and only if it lies in one member of $H|_U$.
The same holds for $H'$, and $H|_U=H'|_U$.
Hence~\lk{section*.2058}{\textup{{\textup  {(ii)}}\null }} follows from~\lk{section*.2057}{\textup{{\textup  {(i)}}\null }} for $H$ and $H'$; in particular, it applies to $H'=H|_U$ because $(H|_U)|_U=H|_U$ (\lk{section*.1381}{Lemma\nobreakspace 13.3.3\null \nobreakspace\textup{{\textup  {(i)}}\null }}).
\end{proof}

\begin{lemma}[Coordinatewise increasing maps transport face collars]
\label{lem:emod-collar-transport}
Let $n\geq1$, let $X$ be a subspace of a topological space $T$, let $(J,\epsilon)\in\cF_n$ be a face, and let $\eta,\eta'>0$ (\lk{definition.17.1.4}{Definition\nobreakspace 17.1.4\null }).
Let $I_1,\ldots,I_n\subseteq\R$ be intervals, let $G$ be a partition of a subset $Y\subseteq\R^n\times T$, and let
\[
  g\colon(I_1\times\cdots\times I_n)\times X\longrightarrow Y,
  \qquad
  g(x,t)=\bigl(g_t(x),t\bigr),
  \qquad
  g_t(x)=\bigl(g_{1,t}(x_1),\ldots,g_{n,t}(x_n)\bigr),
\]
be continuous with every $g_{i,t}$ strictly increasing.
\begin{enumerate}[label=\textup{(\roman*)}]
  \item\ilb{item:emod-coordinatewise-collar-transport-partitions}
    Let $C$ be a box with $W_{J,\eta}^\epsilon(C)\subseteq I_1\times\cdots\times I_n$, and for every $t\in X$ let $C'_t$ be a box with $g_t(W_{J,\eta}^\epsilon(C))\subseteq W_{J,\eta'}^\epsilon(C'_t)$ and $W_{J,\eta'}^\epsilon(C'_t)\times\{t\}\subseteq Y$.
    Suppose that for every $t\in X$ and every $j\in J$, every segment in direction $x_j$ contained in $W_{J,\eta'}^\epsilon(C'_t)\times\{t\}$ lies in one member of $G$.
    Then for every $t\in X$ and every $j\in J$, every segment in direction $x_j$ contained in $W_{J,\eta}^\epsilon(C)\times\{t\}$ lies in one member of $g^*G$ (\lk{definition.13.2.9}{Definition\nobreakspace 13.2.9\null }).
  \item\ilb{item:emod-coordinatewise-collar-transport-regions-coordinate-maps}
    Let $C=\prod_{i=1}^n[c_i^-,c_i^+]$ be a box with $C\cup W_{J,\eta}^\epsilon(C)\subseteq I_1\times\cdots\times I_n$, and for every $t\in X$ let $C'_t=\prod_{i=1}^n[c_{i,t}'^-,c_{i,t}'^+]$ be a box.
    Suppose that for every $t\in X$, every $1\leq i\leq n$, and both signs, $g_{i,t}(c_i^\pm)=c_{i,t}'^\pm$ and $\abs{g_{i,t}(y)-c_{i,t}'^\pm}<\eta'$ whenever $y\in I_i$ satisfies $\abs{y-c_i^\pm}<\eta$.
    Then $g_t(W_{J,\eta}^\epsilon(C))\subseteq W_{J,\eta'}^\epsilon(C'_t)$ for every $t\in X$.
\end{enumerate}
\end{lemma}
\begin{proof}[prf:emod-collar-transport]
\emph{Assertion~\lk{section*.2060}{\textup{{\textup  {(i)}}\null }}.}
Let $t\in X$, let $j\in J$, and let $\sigma=\{(x+ue_j,t):0\leq u\leq\tau\}$ be a segment in $W_{J,\eta}^\epsilon(C)\times\{t\}$ with $\tau>0$.
Along $\sigma$ only coordinate $x_j$ varies, and $g$ acts on it by the continuous increasing function $u\mapsto g_{j,t}(x_j+u)$.
Hence $g(\sigma)$ is a segment in direction $x_j$ contained in $W_{J,\eta'}^\epsilon(C'_t)\times\{t\}$, so it lies in one member $A$ of $G$, and $\sigma\subseteq g^{-1}(A)$.
Being connected, $\sigma$ lies in one component of $g^{-1}(A)$, which is a member of $g^*G$ (\lk{definition.13.2.9}{Definition\nobreakspace 13.2.9\null }).

\emph{Assertion~\lk{section*.2061}{\textup{{\textup  {(ii)}}\null }}.}
Let $t\in X$ and $x\in W_{J,\eta}^\epsilon(C)$.
For every $j\in J$, the bound $\abs{x_j-c_j^{\epsilon_j}}<\eta$ gives $\abs{g_{j,t}(x_j)-c_{j,t}'^{\epsilon_j}}<\eta'$.
For every $m\notin J$, the bounds $c_m^-<x_m<c_m^+$ give $c_{m,t}'^-<g_{m,t}(x_m)<c_{m,t}'^+$, because $g_{m,t}$ is strictly increasing and matches the endpoints.
Hence $g_t(x)\in W_{J,\eta'}^\epsilon(C'_t)$.
\end{proof}

\begin{lemma}[Face collars of a smaller box lie in those of the larger box]
\label{lem:emod-collar-width-monotone}
Let $n\geq1$, let $X$ be a topological space, let $(J,\epsilon)\in\cF_n$ be a face, and let $r\geq0$ and $0<\eta''\leq\eta-r$ (\lk{notation.17.1.2}{Notation\nobreakspace 17.1.2\null }, \lk{definition.17.1.4}{Definition\nobreakspace 17.1.4\null }).
Let $\widetilde C\subseteq C\subseteq\widetilde C^{+r}$ be boxes.
Then $W_{J,\eta''}^\epsilon(\widetilde C)\subseteq W_{J,\eta}^\epsilon(C)$.
In particular, if a partition $H$ of a subset of $\R^n\times X$ containing $W_{J,\eta}^\epsilon(C)\times X$ is $J$-invariant on $W_{J,\eta}^\epsilon(C)\times X$, then $H$ is $J$-invariant on $W_{J,\eta''}^\epsilon(\widetilde C)\times X$.
\end{lemma}
\begin{proof}[prf:emod-collar-width-monotone]
Write $C=\prod_{i=1}^n[c_i^-,c_i^+]$ and $\widetilde C=\prod_{i=1}^n[\widetilde c_i^-,\widetilde c_i^+]$.
The inclusions $\widetilde C\subseteq C\subseteq\widetilde C^{+r}$ give $\abs{\widetilde c_i^\pm-c_i^\pm}\leq r$ and $c_i^-\leq\widetilde c_i^-<\widetilde c_i^+\leq c_i^+$ for every $1\leq i\leq n$.
Let $x\in W_{J,\eta''}^\epsilon(\widetilde C)$.
For every $j\in J$, $\abs{x_j-c_j^{\epsilon_j}}\leq\abs{x_j-\widetilde c_j^{\epsilon_j}}+r<\eta''+r\leq\eta$.
For every $m\notin J$, $c_m^-\leq\widetilde c_m^-<x_m<\widetilde c_m^+\leq c_m^+$.
Hence $x\in W_{J,\eta}^\epsilon(C)$.
The final assertion follows from \lk{section*.2057}{Lemma\nobreakspace 17.1.7\null \nobreakspace\textup{{\textup  {(i)}}\null }}, because every segment in $W_{J,\eta''}^\epsilon(\widetilde C)\times\{t\}$ lies in $W_{J,\eta}^\epsilon(C)\times\{t\}$.
\end{proof}

\begin{lemma}[Restrictions to collared boxes]
\label{lem:emod-collared-restriction}
Let $n\geq1$ and $a\geq0$, and let $P$ be a parameter polytope.
Let $E$ be either a normal family on a box $B'$ over $\DSt{a}\times P$ (\lk{definition.17.1.5}{Definition\nobreakspace 17.1.5\null }), or a flagged-stratified family over $\DSt{a}\times P$ with $B'=\R^n$ (\lk{definition.17.1.6}{Definition\nobreakspace 17.1.6\null }).
Let $B=\prod_{i=1}^n[\ell_i^-,\ell_i^+]$ be a box and let $\eta>0$ satisfy $B^{+\eta}\subseteq\operatorname{int}(B')$.
Then $B$ is collared in $E$ with width $\eta$ if and only if the following two conditions hold.
\begin{enumerate}[label=\textup{(\roman*)}]
  \item\ilb{item:emod-collared-restriction-box-normal}
    The face-refined restriction $F=E\|_B$ (\lk{definition.17.1.4}{Definition\nobreakspace 17.1.4\null }) is a normal family on $B$ over $\DSt{a}\times P$ (\lk{definition.17.1.5}{Definition\nobreakspace 17.1.5\null }).
  \item\ilb{item:emod-collared-restriction-two-sided-product-formulas-box-faces}
    For every face $(J,\epsilon)\in\cF_n$, in the coordinates $\bigl(p_J(x),(x_j-\ell_j^{\epsilon_j})_{j\in J}\bigr)$ (\lk{section*.1503}{Notation\nobreakspace 13.6.1\null \nobreakspace\textup{{\textup  {(1)}}\null }}),
    \[
      E|_{W_{J,\eta}^\epsilon(B)\times\DSt{a}\times P}=F_J^\epsilon|_{\operatorname{int}(p_J(B))\times\DSt{a}\times P}\times(-\eta,\eta)^J,
    \]
    the box analogue of the two-sided normal collar of \lk{definition.13.11.14}{Definition\nobreakspace 13.11.14\null }.
\end{enumerate}
\end{lemma}
\begin{proof}[prf:emod-collared-restriction]
Put $X=\DSt{a}\times P$.
If~\lk{section*.2065}{\textup{{\textup  {(ii)}}\null }} holds, then every two points of $W_{J,\eta}^\epsilon(B)\times X$ over the same point of $X$ that differ only in $x_J$ lie in one stratum of $E|_{W_{J,\eta}^\epsilon(B)\times X}$, so $B$ is collared in $E$ with width $\eta$.
Conversely, assume that $B$ is collared in $E$ with width $\eta$; Steps~1--5 prove~\lk{section*.2064}{\textup{{\textup  {(i)}}\null }}, and Step~6 proves~\lk{section*.2065}{\textup{{\textup  {(ii)}}\null }}.
All points in Steps~1--3 lie over one point of $X$.

\emph{Step~1: points of $W_{J,\eta}^\epsilon(B)$ differing only in coordinates in $J$ lie in one stratum of $E$.}
Let $(J,\epsilon)\in\cF_n$, and let $y,y'\in W_{J,\eta}^\epsilon(B)$ differ only in coordinates in $J$.
Change the coordinates $y_j$ ($j\in J$) into $y'_j$ one at a time along straight segments.
This path stays in the box $W_{J,\eta}^\epsilon(B)$, and each of its segments is a translate in one coordinate $x_j$ with $j\in J$.
Hence the path lies in one stratum of $E|_{W_{J,\eta}^\epsilon(B)\times X}$, and so in one stratum of $E$.

\emph{Step~2: the normalized interior $G$ is a flagged-stratified family.}
Let $\alpha\colon\R^n\to\R^n$ be the coordinatewise increasing affine map with $\alpha(D^n)=B$.
Put $\eta_0=\min\{\tfrac12,\,\min_i2\eta/(\ell_i^+-\ell_i^-)\}$ and $R'=\varrho^{-1}(1-\eta_0)>0$ (\lk{notation.13.6.7}{Notation\nobreakspace 13.6.7\null }).
Then $\alpha$ maps $W_{J,\eta_0}^\epsilon(D^n)$ into $W_{J,\eta}^\epsilon(B)$ for every $(J,\epsilon)\in\cF_n$, and preserves the relation of differing only in the coordinates in $J$.
Set $F=E\|_B$ and $F_\alpha=(\alpha\times\id_X)^*F$ on $D^n\times X$; assertion~\lk{section*.2064}{\textup{{\textup  {(i)}}\null }} says that $F_\alpha\in\Norm_{n,a}(P)$.
Its interior is
\[
  G=\operatorname{int}(F_\alpha)=\bigl((\alpha\circ\varrho^n)\times\id_X\bigr)^*\bigl(E|_{\operatorname{int}(B)\times X}\bigr)
\]
(\lk{definition.13.8.4}{Definition\nobreakspace 13.8.4\null }, \lk{section*.1381}{Lemma\nobreakspace 13.3.3\null \nobreakspace\textup{{\textup  {(i)}}\null }}).
If $B'$ is a box, let $h\colon\R^n\xrightarrow{\cong}\operatorname{int}(B')$ compose $\varrho^n$ with the coordinatewise affine identification $D^n\cong B'$; then $(h\times\id_X)^*(E|_{\operatorname{int}(B')\times X})$ is the interior of a normal family on $D^n$, hence a compact pasting family (\lk{theorem.13.8.11}{Theorem\nobreakspace 13.8.11\null }).
If $B'=\R^n$, put $h=\id$; then $(h\times\id_X)^*E=E$ is flagged-stratified by assumption.
In both cases $(h\times\id_X)^*(E|_{\operatorname{int}(B')\times X})$ is a flagged-stratified family over $X$.
By \lk{lemma.13.4.45}{Lemma\nobreakspace 13.4.45\null }, its restriction to the open box $h^{-1}(\operatorname{int}(B))\times X$ has a row chart at every point, so it satisfies open-skeleton submersion (\lk{proposition.13.4.48}{Proposition\nobreakspace 13.4.48\null }).
The map $h^{-1}\circ\alpha\circ\varrho^n\colon\R^n\xrightarrow{\cong}h^{-1}(\operatorname{int}(B))$ is a product of PL homeomorphisms of open intervals.
Hence $G$ is a flagged-stratified family over $X$ (\lk{proposition.13.5.3}{Proposition\nobreakspace 13.5.3\null }, \lk{section*.1477}{Lemma\nobreakspace 13.5.4\null \nobreakspace\textup{{\textup  {(ii)}}\null }}).

\emph{Step~3: $R'$ is an end radius of $G$.}
Let $1\leq i\leq n$ and $\epsilon\in\{-,+\}$, and let $x$ and $x+\tau e_i$ satisfy $\epsilon x_i>R'$ and $\epsilon(x_i+\tau)>R'$.
The points $u=\varrho^n(x)$ and $u'=\varrho^n(x+\tau e_i)$ differ only in coordinate $i$, and satisfy $\epsilon u_i,\epsilon u'_i>1-\eta_0$.
Put $J=\{j:\abs{u_j}>1-\eta_0\}$ and $\mu_j=\operatorname{sgn}(u_j)$ for every $j\in J$.
Then $i\in J$, $\mu_i=\epsilon$, and $u,u'\in W_{J,\eta_0}^\mu(D^n)$.
By Step~1, the segment from $\alpha(u)$ to $\alpha(u')$ lies in one stratum of $E$.
Because this segment lies in $\operatorname{int}(B)$, the points $\alpha(u)$ and $\alpha(u')$ lie in one member of $E|_{\operatorname{int}(B)\times X}$.
Hence $x$ and $x+\tau e_i$ lie in one stratum of $G$, and therefore $G\in\Past(\FlagR{n}\times X)$ (\lk{definition.13.6.2}{Definition\nobreakspace 13.6.2\null }).

\emph{Step~4: $F_\alpha$ admits uniform single-facet collars of width $\eta_0$.}
Fix $1\leq i\leq n$ and $\epsilon\in\{-,+\}$, and write $\kappa=\kappa_{\{i\}}^\epsilon\colon D^{n-1}\times[0,\eta_0)\to D^n$ and $\zeta(y)=\kappa(y,0)$ (\lk{notation.13.8.1}{Notation\nobreakspace 13.8.1\null }).
Let $\sigma$ be an open face of $D^{n-1}$, let $T\in\{\{0\},(0,\eta_0)\}$, and put $\Pi=\sigma\times T\times X$.
Because $\eta_0\leq\tfrac12$, $\kappa$ maps $\sigma\times T$ homeomorphically onto an open subset of a single open face $\sigma_1$ of $D^n$ with $\kappa^{-1}(\sigma_1)=\sigma\times T$, and $\zeta$ maps $\sigma$ homeomorphically onto an open face $\sigma_2$ of $D^n$.
Because $F=E\|_B$, the members of $F_\alpha$ in $\sigma_1\times X$ are the connected components of the sets $(\alpha\times\id_X)^{-1}(S)\cap(\sigma_1\times X)$ for strata $S$ of $E$ (\lk{definition.13.2.9}{Definition\nobreakspace 13.2.9\null }).
By \lk{section*.1381}{Lemma\nobreakspace 13.3.3\null \nobreakspace\textup{{\textup  {(i)}}\null }}, the members of $(\kappa\times\id_X)^*F_\alpha$ in $\Pi$ are the connected components of the sets $X_S=((\alpha\circ\kappa)\times\id_X)^{-1}(S)\cap\Pi$, and the members of $(F_\alpha)_{\{i\}}^\epsilon=(\zeta\times\id_X)^*F_\alpha$ in $\sigma\times X$ are the connected components of the sets $Y_S=((\alpha\circ\zeta)\times\id_X)^{-1}(S)\cap(\sigma\times X)$.

For every $(y,w)\in D^{n-1}\times[0,\eta_0)$ and every $c\in X$, put $u=\zeta(y)$, $u'=\kappa(y,w)$, $J=\{j\in\{1,\ldots,n\}:\abs{u_j}>1-\eta_0\}$, and $\mu_j=\operatorname{sgn}(u_j)$ for every $j\in J$.
Since $\eta_0\leq\tfrac12$ and $u_i=\epsilon$, we have $i\in J$, $\mu_i=\epsilon$, and both $u$ and $u'$ lie in $W_{J,\eta_0}^\mu(D^n)$ and differ only in coordinate $i\in J$.
Hence $\alpha(u)$ and $\alpha(u')$ lie in $W_{J,\eta}^\mu(B)$ and differ only in coordinate $i\in J$, so $(\alpha(u),c)$ and $(\alpha(u'),c)$ lie in one stratum of $E$ by Step~1.
Consequently, for every stratum $S$ of $E$, we have $(y,w,c)\in X_S$ if and only if $(y,c)\in Y_S$ and $w\in T$.
Because $T$ is connected, the connected components of $X_S$ are the products of the connected components of $Y_S$ with $T$.
Thus $(\kappa\times\id_X)^*F_\alpha$ and $(F_\alpha)_{\{i\}}^\epsilon\times[0,\eta_0)_{\mathrm{st}}$ have the same members in every piece $\Pi$.
Since both partitions refine the partition of $D^{n-1}\times[0,\eta_0)\times X$ into the pieces $\Pi$, we obtain
\[
  (\kappa\times\id_X)^*F_\alpha=(F_\alpha)_{\{i\}}^\epsilon\times[0,\eta_0)_{\mathrm{st}}.
\]

\emph{Step~5: assertion~\lk{section*.2064}{\textup{{\textup  {(i)}}\null }}.}
By Step~3 and \lk{theorem.13.8.11}{Theorem\nobreakspace 13.8.11\null }, the closed-cube extension $\widehat G$ lies in $\Norm_{n,a}(P)$ and has interior $\widehat G^\circ=(\varrho^n\times\id_X)_*G=F_\alpha^\circ$ (\lk{construction.13.8.5}{Construction\nobreakspace 13.8.5\null }, \lk{section*.1381}{Lemma\nobreakspace 13.3.3\null \nobreakspace\textup{{\textup  {(i)}}\null }}).
The members of $F_\alpha$ are nonempty and connected, and each lies in the product of one open face of $D^n$ with one row of $X$, because $F=E\|_B$ and $E$ refines the rows (\lk{definition.17.1.4}{Definition\nobreakspace 17.1.4\null }, \lk{section*.1378}{Definition\nobreakspace 13.2.25\null \nobreakspace\textup{{\textup  {(i)}}\null }}).
By Step~4, $F_\alpha$ admits uniform single-facet collars of width $\eta_0\in(0,1)$, and $\widehat G$ admits uniform single-facet collars (\lk{definition.13.8.6}{Definition\nobreakspace 13.8.6\null }, \lk{section*.1534}{Definition\nobreakspace 13.8.7\null \nobreakspace\textup{{\textup  {(2)}}\null }}).
By \lk{lemma.13.8.9}{Lemma\nobreakspace 13.8.9\null }, we conclude that $F_\alpha=\widehat G\in\Norm_{n,a}(P)$.

\emph{Step~6: assertion~\lk{section*.2065}{\textup{{\textup  {(ii)}}\null }}.}
Fix $(J,\epsilon)\in\cF_n$, write $W=W_{J,\eta}^\epsilon(B)$, let $\sigma=W\cap\{x_J=\ell_J^\epsilon\}$ be the open face of $B$, and let $\pi\colon W\to\sigma$ reset $x_J$ to $\ell_J^\epsilon$.
By Step~1, every $(y,c)\in W\times X$ lies in the same stratum of $E|_{W\times X}$ as $(\pi(y),c)$.
Hence every member $A$ of $E|_{W\times X}$ satisfies $(\pi\times\id_X)(A)\subseteq A$ and $A=(\pi\times\id_X)^{-1}(A\cap(\sigma\times X))$.
Let $S$ be the stratum of $E$ containing $A$.
The set $A\cap(\sigma\times X)=(\pi\times\id_X)(A)$ is connected, and the component of $S\cap(\sigma\times X)$ containing it is a connected subset of $S\cap(W\times X)$ meeting $A$, hence contained in $A$.
So $A\cap(\sigma\times X)$ is a member of $E|_{\sigma\times X}$, and the members of $E|_{W\times X}$ are the sets $(\pi\times\id_X)^{-1}(A')$ for the members $A'$ of $E|_{\sigma\times X}$.
Since $F|_{\sigma\times X}=E|_{\sigma\times X}$ (\lk{definition.17.1.4}{Definition\nobreakspace 17.1.4\null }), the restricted collar profile $F_J^\epsilon|_{\operatorname{int}(p_J(B))\times X}$ is $E|_{\sigma\times X}$ under $p_J$ (\lk{definition.17.1.5}{Definition\nobreakspace 17.1.5\null }, \lk{section*.1381}{Lemma\nobreakspace 13.3.3\null \nobreakspace\textup{{\textup  {(i)}}\null }}).
This proves~\lk{section*.2065}{\textup{{\textup  {(ii)}}\null }}.
\end{proof}

\begin{lemma}[Collars over a subset of the base are detected on fibres and base changes]
\label{lem:emod-collared-fibrewise}
Let $n\geq1$ and $a\geq0$, let $P$ be a parameter polytope, let $E$ be as in \lk{lemma.17.1.10}{Lemma\nobreakspace 17.1.10\null } on $B'$ over $\DSt{a}\times P$, let $B$ be a box, and let $\eta>0$ satisfy $B^{+\eta}\subseteq\operatorname{int}(B')$.
Let $Q\subseteq\DSt{a}\times P$.
Then $B$ is collared in $E$ over $Q$ with width $\eta$ (\lk{definition.17.1.6}{Definition\nobreakspace 17.1.6\null }) if and only if, for every $c\in Q$, $B$ is collared with width $\eta$ in the fibre $E_c$, the base change of $E$ along $\{c\}\hookrightarrow\DSt{a}\times P$.
If $Q$ is the image of an injective stratified PL map $g\colon\DSt{a'}\times P'\to\DSt{a}\times P$, then $B$ is collared in $E$ over $Q$ with width $\eta$ if and only if $B$ is collared with width $\eta$ in $g^*E$, a family of the same kind as $E$ (\lk{theorem.13.9.1}{Theorem\nobreakspace 13.9.1\null }).
\end{lemma}
\begin{proof}[prf:emod-collared-fibrewise]
Fix a face $(J,\epsilon)\in\cF_n$ and put $W=W_{J,\eta}^\epsilon(B)$.
By \lk{section*.2057}{Lemma\nobreakspace 17.1.7\null \nobreakspace\textup{{\textup  {(i)}}\null }} applied to the restriction of $E$ over $Q$, the partition $E$ is $J$-invariant on $W\times Q$ if and only if, for every $c\in Q$ and every $j\in J$, every segment in direction $x_j$ contained in $W\times\{c\}$ lies in one member of $E$.
This condition is the conjunction, over $c\in Q$, of the same condition for the fibre $E_c$.
Hence it suffices to prove the second statement, whose case $Q=\{c\}$ is the first.

Let $g\colon\DSt{a'}\times P'\to\DSt{a}\times P$ be injective stratified PL with image $Q$, let $c'\in\DSt{a'}\times P'$ and $j\in J$, and let $\sigma$ be a segment in direction $x_j$ contained in $W\times\{c'\}$.
Let $g_m$ be the restriction of $g$ to the row of $\DSt{a'}\times P'$ containing $c'$.
Over this row, the members of $g^*E$ are the connected components of the nonempty sets $(\id\times g_m)^{-1}(S)$ with $S\in E$ (\lk{definition.13.3.2}{Definition\nobreakspace 13.3.2\null }).
Because $\sigma$ is connected and lies over one point, $\sigma$ lies in one member of $g^*E$ if and only if $(\id\times g)(\sigma)$ lies in one member of $E$.
Since $g$ is a bijection onto $Q$, \lk{section*.2057}{Lemma\nobreakspace 17.1.7\null \nobreakspace\textup{{\textup  {(i)}}\null }} for $g^*E$ shows that $B$ is collared with width $\eta$ in $g^*E$ if and only if $B$ is collared with width $\eta$ in $E$ over $Q$.
By \lk{theorem.13.9.1}{Theorem\nobreakspace 13.9.1\null }, $g^*E$ is a family of the same kind as $E$.
\end{proof}

\begin{construction}[Outward continuation]
\label{con:emod-outward-continuation}
Let $n\geq1$ and $k\geq0$, let $P$ be a parameter polytope (\lk{definition.11.2.39}{Definition\nobreakspace 11.2.39\null }), and let $F\in\Norm_{n,k}(P)$ on $D_1=D^n$ have collar width $\delta\in(0,1)$ (\lk{definition.13.8.7}{Definition\nobreakspace 13.8.7\null }, \lk{notation.17.1.2}{Notation\nobreakspace 17.1.2\null }).
For $D_1=D^n$, use the continuation $\operatorname{ext}(F)$ of \lk{construction.13.8.12}{Construction\nobreakspace 13.8.12\null }.
For a normal family $F$ on a box $B$ over $\DSt{k}\times P$ (\lk{definition.17.1.5}{Definition\nobreakspace 17.1.5\null }), let $\alpha_B\colon\R^n\to\R^n$ be the coordinatewise increasing affine map with $\alpha_B(D_1)=B$, and define
\[
  \operatorname{ext}(F)=\bigl(\alpha_B^{-1}\times\id_{\DSt{k}\times P}\bigr)^*\operatorname{ext}\bigl((\alpha_B|_{D_1}\times\id_{\DSt{k}\times P})^*F\bigr).
\]
\end{construction}

\begin{lemma}[Outward continuation restricts to the original family and commutes with transport]
\label{lem:emod-outward-continuation-restriction}
Let $n\geq1$ and $k\geq0$, and let $P$ be a parameter polytope.
We use \lk{construction.17.1.12}{Construction\nobreakspace 17.1.12\null }.
\begin{enumerate}[label=\textup{(\roman*)}]
  \item\ilb{item:emod-outward-continuation-independent}
    For every normal family $F$ on a box $B$ over $\DSt{k}\times P$, the partition $\operatorname{ext}(F)$ does not depend on the choice of collar width $\delta$, agrees with $F^\circ$ on $\operatorname{int}(B)\times\DSt{k}\times P$, and satisfies $\operatorname{ext}(F)\|_B=F$ (\lk{definition.17.1.4}{Definition\nobreakspace 17.1.4\null }).
  \item\ilb{item:emod-outward-continuation-transport}
    Let $F_1$ and $F_2$ be normal families on boxes $B_1$ and $B_2$ over $\DSt{k}\times P$, and let
    \[
      h\colon\R^n\times P\xrightarrow{\;\cong\;}\R^n\times P,
      \qquad
      h(x,q)=\bigl(h_{1,q}(x_1),\ldots,h_{n,q}(x_n),q\bigr),
    \]
    be a homeomorphism with every $h_{i,q}$ strictly increasing, such that $h(B_2\times P)=B_1\times P$ and $(h|_{B_2\times P}\times\id_{\DSt{k}})^*F_1=F_2$.
    Then $(h\times\id_{\DSt{k}})^*\operatorname{ext}(F_1)=\operatorname{ext}(F_2)$.
\end{enumerate}
\end{lemma}
\begin{proof}[prf:emod-outward-continuation-restriction]
By affine transport, it suffices to prove both assertions for $B=B_1=B_2=D_1$.
Put $X=\DSt{k}\times P$.

\emph{Assertion~\lk{section*.2068}{\textup{{\textup  {(i)}}\null }}.}
Let $F\in\Norm_{n,k}(P)$ on $D_1$ have collar width $\delta\in(0,1)$.
Because $\beta_\delta^n\times\id_X\colon\R^n\times X\xrightarrow{\cong}\operatorname{int}(D_1)\times X$ is a homeomorphism, the members of $\operatorname{ext}(F)$ are the preimages $(\beta_\delta^n\times\id_X)^{-1}(S)$ for $S\in F^\circ$.
For every $1\leq i\leq n$ and every $\epsilon\in\{-,+\}$, $F^\circ$ is invariant under translation in $x_i$ on $\{x\in\operatorname{int}(D_1):\epsilon x_i>1-\delta\}\times X$ (\lk{section*.1534}{Definition\nobreakspace 13.8.7\null \nobreakspace\textup{{\textup  {(2)}}\null }}).
Because $\beta_\delta$ fixes $[-(1-\delta),1-\delta]$ and maps $\{\epsilon y>1-\delta\}$ into $\{\epsilon u>1-\delta\}\cap(-1,1)$, changing one coordinate at a time from $x$ to $\beta_\delta^n(x)$ shows that for every $(x,t,q)\in\operatorname{int}(D_1)\times X$, the points $(x,t,q)$ and $(\beta_\delta^n(x),t,q)$ lie in the same member of $F^\circ$.
Hence $(\beta_\delta^n\times\id_X)^{-1}(S)\cap(\operatorname{int}(D_1)\times X)=S$ for every $S\in F^\circ$, so $\operatorname{ext}(F)|_{\operatorname{int}(D_1)\times X}=F^\circ$.
For every $\eta\in(0,\delta]$ and every $y\in\R$ with $\epsilon y>1-\eta/2$, both $\beta_\delta(y)$ and $\beta_\delta(\epsilon(1-\eta/2))$ lie in $\{\epsilon u>1-\delta\}\cap(-1,1)$.
Changing one coordinate at a time therefore shows that every $(x,t,q)\in\R^n\times X$ lies in the same member of $\operatorname{ext}(F)$ as $(\clamp_{D_1^{-\eta/2}}(x),t,q)$.
Consequently, two points of $\R^n\times X$ lie in one member of $\operatorname{ext}(F)$ if and only if their clamps under $\clamp_{D_1^{-\eta/2}}\times\id_X$ lie in one member of $F^\circ$.
Taking $\eta$ smaller than two valid collar widths $\delta_1,\delta_2$ shows that $\operatorname{ext}(F)$ does not depend on $\delta$.

Finally, let $(J,\epsilon)\in\cF_n$, and let $\sigma_J^\epsilon=\mathring D^n_{J,\epsilon}$ be the open face of $D_1$ (\lk{notation.13.8.1}{Notation\nobreakspace 13.8.1\null }).
For every $(x,t,q)\in\sigma_J^\epsilon\times X$, we have $\beta_\delta(x_j)=\epsilon_j(1-\delta+\delta^2/2)\in\{\epsilon_j u>1-\delta\}\cap(-1,1)$ for every $j\in J$, so changing $x_j$ from $\beta_\delta(x_j)$ to $\epsilon_j(1-\delta/2)$ stays in $\{\epsilon_j u>1-\delta\}\cap(-1,1)$, while for $m\notin J$ changing $x_m$ to $\beta_\delta(x_m)$ stays in $\{\pm u_m>1-\delta\}$ whenever $\abs{x_m}>1-\delta$.
Hence $(\beta_\delta^n(x),t,q)$ lies in the same member of $F^\circ$ as the point obtained from $(x,t,q)$ by setting $x_J=\epsilon_J(1-\delta/2)$.
By \lk{definition.13.8.6}{Definition\nobreakspace 13.8.6\null } and \lk{lemma.13.8.8}{Lemma\nobreakspace 13.8.8\null }, the connected components of the traces of $F^\circ$ on $\{x_J=\epsilon_J(1-\delta/2)\}\times X$ identify with $F|_{\sigma_J^\epsilon\times X}$, so $\operatorname{ext}(F)|_{\sigma_J^\epsilon\times X}=F|_{\sigma_J^\epsilon\times X}$.
Combining all open faces (including $\operatorname{int}(D_1)$) yields $\operatorname{ext}(F)\|_{D_1}=F$.

\emph{Assertion~\lk{section*.2069}{\textup{{\textup  {(ii)}}\null }}.}
Choose a common collar width $\delta\in(0,1)$ of $F_1$ and $F_2$.
Because $P$ is compact and $h_{i,q}(\pm1)=\pm1$ for all $1\leq i\leq n$ and $q\in P$, choose $\eta\in(0,\delta)$ such that $\epsilon h_{i,q}(\epsilon(1-\eta/2))>1-\delta$ for all $1\leq i\leq n$, $q\in P$, and $\epsilon\in\{-,+\}$.
Let $(x,t,q)\in\R^n\times X$ and put $z=\clamp_{D_1^{-\eta/2}}(x)\in\operatorname{int}(D_1)$.
By the proof of~\lk{section*.2068}{\textup{{\textup  {(i)}}\null }}, $(x,t,q)$ and $(z,t,q)$ lie in one member of $\operatorname{ext}(F_2)$.
For every $1\leq i\leq n$ with $x_i\neq z_i$, writing $\epsilon_i=\operatorname{sgn}(x_i)$, strict monotonicity of $h_{i,q}$ places both $h_{i,q}(x_i)$ and $h_{i,q}(z_i)$ in $\{\epsilon_i u>1-\delta\}$, where $\operatorname{ext}(F_1)$ is invariant under translation in $x_i$.
Changing one coordinate at a time shows that $(h_q(x),t,q)$ and $(h_q(z),t,q)$ lie in one member of $\operatorname{ext}(F_1)$, so $(x,t,q)$ and $(z,t,q)$ lie in one member of $(h\times\id_{\DSt{k}})^*\operatorname{ext}(F_1)$.
Because $h$ is a homeomorphism preserving $\operatorname{int}(D_1)\times P$ and $(h|_{\operatorname{int}(D_1)\times P}\times\id_{\DSt{k}})^*F_1^\circ=F_2^\circ$, both $(h\times\id_{\DSt{k}})^*\operatorname{ext}(F_1)$ and $\operatorname{ext}(F_2)$ induce the same partition $F_2^\circ$ on $\operatorname{int}(D_1)\times X$.
Hence two points of $\R^n\times X$ lie in one member of $(h\times\id_{\DSt{k}})^*\operatorname{ext}(F_1)$ if and only if they lie in one member of $\operatorname{ext}(F_2)$, so $(h\times\id_{\DSt{k}})^*\operatorname{ext}(F_1)=\operatorname{ext}(F_2)$.
\end{proof}

\begin{lemma}[Pasting families are outward continuations of large boxes]
\label{lem:emod-collar-form}
Let $n\geq1$ and $k\geq0$, let $P$ be a parameter polytope (\lk{definition.11.2.39}{Definition\nobreakspace 11.2.39\null }), and put $X=\DSt{k}\times P$.
We use \lk{notation.17.1.2}{Notation\nobreakspace 17.1.2\null } and \lk{construction.17.1.12}{Construction\nobreakspace 17.1.12\null }.
\begin{enumerate}[label=\textup{(\roman*)}]
  \item\ilb{item:emod-collar-form-large-boxes-collared-beyond-end-radius}
    Let $E\in\Past(\FlagR{n}\times X)$ have end radius $R>0$ (\lk{definition.13.6.2}{Definition\nobreakspace 13.6.2\null }), and let $B=\prod_{i=1}^n[-M_i,M_i]$ with $M_i>R$ for every $1\leq i\leq n$.
    Then $B$ is collared in $E$ with width $\min_{1\leq i\leq n}(M_i-R)>0$ (\lk{definition.17.1.6}{Definition\nobreakspace 17.1.6\null }), and $E=\operatorname{ext}(E\|_B)$.
  \item\ilb{item:emod-collar-form-continuation-normal-family-beyond-box}
    Let $F$ be a normal family on a box $B=\prod_{i=1}^n[\ell_i^-,\ell_i^+]$ over $X$ (\lk{definition.17.1.5}{Definition\nobreakspace 17.1.5\null }).
    Then $\operatorname{ext}(F)\in\Past(\FlagR{n}\times X)$.
    Let $1\leq i\leq n$ and $\delta>0$, and let $H\subseteq\R^n$ be one of the half-spaces $\{x_i>\ell_i^+-\delta\}$ and $\{x_i<\ell_i^-+\delta\}$.
    If $F^\circ$ is invariant under translation in $x_i$ on $(H\cap\operatorname{int}(B))\times X$, then $\operatorname{ext}(F)$ is invariant under translation in $x_i$ on $H\times X$.
    If $\delta$ is a collar width of $F$, this holds for both half-spaces.
\end{enumerate}
\end{lemma}
\begin{proof}[prf:emod-collar-form]
Let $F$ be a normal family on a box $B$ over $X$, let $\alpha_B$ be as in \lk{construction.17.1.12}{Construction\nobreakspace 17.1.12\null }, and let $G=(\alpha_B|_{D_1}\times\id_X)^*F\in\Norm_{n,k}(P)$.
For a collar width $\lambda\in(0,1)$ of $G$, put $h_\lambda=\alpha_B\circ\beta_\lambda^n\circ\alpha_B^{-1}\colon\R^n\xrightarrow{\cong}\operatorname{int}(B)$ (\lk{construction.13.8.12}{Construction\nobreakspace 13.8.12\null }).
Then
\begin{equation}\label{eq:emod-collar-form-compression}
  \operatorname{ext}(F)
  =\bigl((\beta_\lambda^n\circ\alpha_B^{-1})\times\id_X\bigr)^*G^\circ
  =(h_\lambda\times\id_X)^*F^\circ
\end{equation}
(\lk{section*.1381}{Lemma\nobreakspace 13.3.3\null \nobreakspace\textup{{\textup  {(i)}}\null }}).
By \lk{lemma.13.8.8}{Lemma\nobreakspace 13.8.8\null } and \lk{section*.2068}{Lemma\nobreakspace 17.1.13\null \nobreakspace\textup{{\textup  {(i)}}\null }}, we may choose $\lambda$ arbitrarily small.

\emph{Assertion~\lk{section*.2071}{\textup{{\textup  {(i)}}\null }}.}
Put $\eta=\min_i(M_i-R)>0$.
On $W_{J,\eta}^\epsilon(B)$ every $j\in J$ satisfies $\epsilon_jx_j>M_j-\eta\geq R$.
Thus $E$ is $J$-invariant on $W_{J,\eta}^\epsilon(B)\times X$ by \lk{lemma.13.6.8}{Lemma\nobreakspace 13.6.8\null }, so $B$ is collared in $E$ with width $\eta$.
By \lk{section*.2064}{Lemma\nobreakspace 17.1.10\null \nobreakspace\textup{{\textup  {(i)}}\null }}, $F=E\|_B$ is a normal family on $B$, and $F^\circ=E|_{\operatorname{int}(B)\times X}$ (\lk{definition.17.1.4}{Definition\nobreakspace 17.1.4\null }).

Choose $\lambda<\min_i(1-R/M_i)$.
The $i$-th coordinate $x_i\mapsto M_i\beta_\lambda(x_i/M_i)$ of $h_\lambda$ fixes $[-M_i(1-\lambda),M_i(1-\lambda)]$ and maps each of the two complementary rays into itself.
Since $M_i(1-\lambda)>R$, changing one coordinate at a time from $x$ to $h_\lambda(x)$ shows that $(x,c)$ and $(h_\lambda(x),c)$ lie in one stratum of $E$ for every $(x,c)\in\R^n\times X$ (\lk{definition.13.6.2}{Definition\nobreakspace 13.6.2\null }).
Hence $(h_\lambda\times\id_X)^{-1}(S)=S$ for every stratum $S$ of $E$, and $S$ is connected.
By \lk{equation.17.1}{Equation\nobreakspace 17.1\null } and \lk{section*.1381}{Lemma\nobreakspace 13.3.3\null \nobreakspace\textup{{\textup  {(i)}}\null }}, $\operatorname{ext}(F)=(h_\lambda\times\id_X)^*E=E$.

\emph{Assertion~\lk{section*.2072}{\textup{{\textup  {(ii)}}\null }}.}
The family $G^\circ$ is flagged-stratified (\lk{section*.1533}{Definition\nobreakspace 13.8.7\null \nobreakspace\textup{{\textup  {(1)}}\null }}), and $\beta_\lambda^n\circ\alpha_B^{-1}\colon\R^n\to\operatorname{int}(D_1)$ is a product of increasing PL homeomorphisms.
By \lk{equation.17.1}{Equation\nobreakspace 17.1\null }, $\operatorname{ext}(F)$ is a flagged-stratified family over $X$ (\lk{proposition.13.5.3}{Proposition\nobreakspace 13.5.3\null }, \lk{section*.1477}{Lemma\nobreakspace 13.5.4\null \nobreakspace\textup{{\textup  {(ii)}}\null }}).

Put $s_i=\tfrac12(\ell_i^+-\ell_i^-)$, and suppose that $F^\circ$ is invariant under translation in $x_i$ on $(H\cap\operatorname{int}(B))\times X$.
If $\delta<2s_i$, choose $\lambda<1-\abs{1-\delta/s_i}$.
The map $\alpha_B^{-1}$ sends the plane $\partial H$ to $\{u_i=\pm(1-\delta/s_i)\}$, which $\beta_\lambda^n$ preserves, so $h_\lambda(H)\subseteq H\cap\operatorname{int}(B)$.
If $\delta\geq2s_i$, this inclusion holds because $\operatorname{int}(B)\subseteq H$.
Hence $h_\lambda\times\id_X$ maps every segment in direction $x_i$ contained in $H\times X$ onto such a segment in $(H\cap\operatorname{int}(B))\times X$, which lies in one member of $F^\circ$.
By \lk{equation.17.1}{Equation\nobreakspace 17.1\null }, the original segment lies in one member of $\operatorname{ext}(F)$.

If $\delta$ is a collar width of $F$, then $F^\circ$ is invariant under translation in $x_i$ on $(H\cap\operatorname{int}(B))\times X$, because $(0,\delta)$ is one member of the interval factor in \lk{definition.17.1.5}{Definition\nobreakspace 17.1.5\null }.
A collar width $\lambda$ of $G$ gives the collar width $\lambda\min_is_i$ of $F$.
Hence every $R>\max_i\max\{\abs{\ell_i^-},\abs{\ell_i^+}\}$ is an end radius of $\operatorname{ext}(F)$, and $\operatorname{ext}(F)\in\Past(\FlagR{n}\times X)$ (\lk{definition.13.6.2}{Definition\nobreakspace 13.6.2\null }).
\end{proof}

In particular, for every $Y\in\Past(\FlagR{n})$ with end radius $R>0$ and every $M>R$, the cube $D_M$ is collared in $Y$ with width $M-R$ and $\operatorname{ext}(Y\|_{D_M})=Y$ (\lk{section*.2071}{Lemma\nobreakspace 17.1.14\null \nobreakspace\textup{{\textup  {(i)}}\null }}).

\begin{construction}[Moving boxes and box charts]
\label{con:emod-box-charts}
Let $n\geq1$ and $b\geq0$; we use \lk{definition.17.1.1}{Definition\nobreakspace 17.1.1\null }.
\begin{enumerate}[label=\textup{(\arabic*)}]
  \item\ilb{item:emod-box-charts-moving-chains-nested-boxes}
    The $p$-simplices of $\operatorname{BoxCh}_b$ are the \emph{moving box chains} $\mathbf B=(B_0\boxin B_1\boxin\cdots\boxin B_b)$ in $\R^n$ given by PL endpoint functions $\ell_{i,b}^-<\cdots<\ell_{i,0}^-<\ell_{i,0}^+<\cdots<\ell_{i,b}^+$ on $\Delta^p$, with $B_r(q)=\prod_{i=1}^n[\ell_{i,r}^-(q),\ell_{i,r}^+(q)]$ for $0\leq r\leq b$.
    A $p$-simplex of $\operatorname{BoxCh}_0$ is a \emph{moving box}.
    An operator $\sigma\colon[p']\to[p]$ acts by precomposition with $\abs{\sigma}$.
  \item\ilb{item:emod-box-charts-nested-chains}
    The $p$-simplices of $\Chart_b^{\mathrm{box}}$ are the tuples $\phi=(\phi_1,\ldots,\phi_n)$ of jointly PL maps $\phi_i\colon[-(b+1),b+1]\times\Delta^p\to\R$, strictly increasing in the first coordinate, such that every map $(y,q)\mapsto(\phi_i(y,q),q)$ has a jointly PL inverse on its image and the functions $\phi_i(\pm(r+1),-)$ with $0\leq r\leq b$ are the endpoint functions $\ell_{i,r}^\pm$ of some $\mathbf B\in(\operatorname{BoxCh}_b)_p$; such a $\phi$ \emph{lifts} $\mathbf B$.
    An operator $\sigma\colon[p']\to[p]$ acts by precomposition with $\id\times\abs{\sigma}$.
  \item\ilb{item:emod-box-charts-integer-grid}
    Define the strictly increasing piecewise affine bijection $\tau_b\colon[0,2b+1]\xrightarrow{\cong}[-(b+1),b+1]$ by
    \[
      \tau_b(y)=
      \left\{\begin{equations*}[l'l][t]
        y-(b+1), & 0\leq y\leq b,\\
        2y-(2b+1), & b\leq y\leq b+1,\\
        y-b, & b+1\leq y\leq 2b+1,
      \end{equations*}\right.
    \]
    which sends $b-r\mapsto-(r+1)$ and $b+1+r\mapsto r+1$ for every $0\leq r\leq b$.
    Pulling back moving grid lists $(a_{i,0}<\cdots<a_{i,2b+1})$ in $[0,1]$ and charts $\psi_i\colon[0,2b+1]\times\Delta^p\to[0,1]$ of \lk{definition.14.4.1}{Definition\nobreakspace 14.4.1\null } along $\tau_b^{-1}$ identifies $(\operatorname{List}_{2b+1})^n$ and $(\Chart_{2b+1})^n$ with the subcomplexes
    \[
      \operatorname{BoxCh}_b^I\subseteq\operatorname{BoxCh}_b,
      \qquad
      \Chart_b^{\mathrm{box},I}\subseteq\Chart_b^{\mathrm{box}}
    \]
    of moving box chains and box charts with image in $[0,1]^n$.
\end{enumerate}
\end{construction}

\begin{notation}[Graphs, interiors, clamping, and face-refined restrictions of moving boxes]
\label{not:emod-moving-box-graph}
Let $n\geq1$ and $a,p\geq0$, and let $B\in(\operatorname{BoxCh}_0)_p$ be a moving box with endpoint functions $\ell_i^\pm$ (\lk{construction.17.1.15}{Construction\nobreakspace 17.1.15\null }).
Set
\begin{equations*}[rL]
  \angles{B}&=\bigl\{(x,t,q)\in\R^n\times\DSt{a}\times\Delta^p:x\in B(q)\bigr\},\\
  \operatorname{int}\angles{B}&=\bigl\{(x,t,q)\in\R^n\times\DSt{a}\times\Delta^p:x\in\operatorname{int}(B(q))\bigr\},
\end{equations*}
and define $\clamp_{\angles{B}}\colon\R^n\times\DSt{a}\times\Delta^p\to\angles{B}$ by $\clamp_{\angles{B}}(x,t,q)=(\clamp_{B(q)}(x),t,q)$ (\lk{notation.17.1.2}{Notation\nobreakspace 17.1.2\null }).
For $J\subseteq\{1,\ldots,n\}$ and $\epsilon\in\{-,+\}^J$, the \emph{open face} $\angles{B}_{J,\epsilon}$ is the set of all $(x,t,q)\in\angles{B}$ with
\[
  x_j=\ell_j^{\epsilon_j}(q)\ \text{for }j\in J,
  \qquad
  \ell_i^-(q)<x_i<\ell_i^+(q)\ \text{for }i\notin J.
\]
We stratify $\angles{B}$ by the sets $\angles{B}_{J,\epsilon}\cap(\R^n\times\Row_m^a\times\Delta^p)$ with $0\leq m\leq a$.
For a partition $E$ of a subset of $\R^n\times\DSt{a}\times\Delta^p$ containing $\angles{B}$, write $E\|_B$ for the partition of $\angles{B}$ whose members are those of the restrictions $E|_{\angles{B}_{J,\epsilon}}$ to all open faces, including $\operatorname{int}\angles{B}$ (\lk{definition.13.2.9}{Definition\nobreakspace 13.2.9\null }).
\end{notation}

\begin{definition}[Fibrewise collared moving boxes]
\label{def:emod-fibrewise-collared}
Let $n\geq1$ and $a,p\geq0$, let $B\in(\operatorname{BoxCh}_0)_p$ be a moving box (\lk{construction.17.1.15}{Construction\nobreakspace 17.1.15\null }), and let $E$ be a partition of a subset of $\R^n\times\DSt{a}\times\Delta^p$.
For $\eta>0$, the moving box $B$ is \emph{fibrewise collared in $E$ with width $\eta$} if, for every $q\in\Delta^p$ and every face $(J,\epsilon)\in\cF_n$, the set $W_{J,\eta}^\epsilon(B(q))\times\DSt{a}\times\{q\}$ lies in the domain of $E$ and $E$ is $J$-invariant on this set (\lk{definition.17.1.4}{Definition\nobreakspace 17.1.4\null }).
It is \emph{fibrewise collared in $E$} if it is so with some width $\eta>0$.
\end{definition}

For a flagged-stratified family $E$ on $\R^n$, the condition at $q$ says that $B(q)$ is collared in $E$ over $\DSt{a}\times\{q\}$ with width $\eta$ (\lk{definition.17.1.6}{Definition\nobreakspace 17.1.6\null }).
For a normal family $E$ on a fixed box $B'$, the latter requires in addition that $B(q)^{+\eta}\subseteq\operatorname{int}(B')$.

\begin{construction}[Slope-$1$ chart extension]
\label{con:emod-chart-extension}
Let $n\geq1$ and $b,p\geq0$, and let $\phi\in(\Chart_b^{\mathrm{box}})_p$ be a box chart lifting $\mathbf B=(B_0\boxin\cdots\boxin B_b)\in(\operatorname{BoxCh}_b)_p$ (\lk{construction.17.1.15}{Construction\nobreakspace 17.1.15\null }).
Its \emph{slope-$1$ exterior extension} is the map $\operatorname{ext}_1(\phi)=(\operatorname{ext}_1(\phi)_1,\ldots,\operatorname{ext}_1(\phi)_n)\colon\R^n\times\Delta^p\to\R^n\times\Delta^p$ over $\Delta^p$ given coordinatewise by
\[
  \operatorname{ext}_1(\phi)_i(y,q)=
  \left\{\begin{equations*}[l'l][t]
    \phi_i(-(b+1),q)+(y+b+1), & y\leq-(b+1),\\
    \phi_i(y,q), & \abs{y}\leq b+1,\\
    \phi_i(b+1,q)+(y-b-1), & y\geq b+1.
  \end{equations*}\right.
\]
When a formula lists the parameter $q$ separately, $\operatorname{ext}_1(\phi)(y,q)$ denotes the point $\bigl(\operatorname{ext}_1(\phi)_i(y_i,q)\bigr)_{1\leq i\leq n}$ of $\R^n$.
\end{construction}

\begin{lemma}[Chart extensions are flag automorphisms intertwining clamping]
\label{lem:emod-chart-extension}
In the setting of \lk{construction.17.1.18}{Construction\nobreakspace 17.1.18\null }, $\operatorname{ext}_1(\phi)$ is a coordinatewise PL flag automorphism of $\R^n\times\Delta^p$ over $\Delta^p$, and for every $q\in\Delta^p$ and every $0\leq m\leq b$,
\[
  \clamp_{B_m(q)}\circ\operatorname{ext}_1(\phi)(-,q)=\operatorname{ext}_1(\phi)(-,q)\circ\clamp_{D_{m+1}}
\]
(\lk{notation.17.1.2}{Notation\nobreakspace 17.1.2\null }).
\end{lemma}
\begin{proof}[prf:emod-chart-extension]
Let $1\leq i\leq n$ and $q\in\Delta^p$.
The function $\phi_i(-,q)$ is strictly increasing on $[-(b+1),b+1]$ and sends $\pm(m+1)$ to the endpoints $\ell_{i,m}^\pm(q)$ of $B_m(q)$ (\lk{construction.17.1.15}{Construction\nobreakspace 17.1.15\null }).
On each of the rays $\{y\leq-(b+1)\}$ and $\{y\geq b+1\}$, $\operatorname{ext}_1(\phi)_i(-,q)$ is a translation that agrees with $\phi_i(-,q)$ at the endpoint.
Hence $\operatorname{ext}_1(\phi)_i(-,q)$ is a strictly increasing homeomorphism of $\R$, jointly PL in $(y,q)$ with jointly PL inverse (\lk{proposition.A.11.2}{Proposition\nobreakspace A.11.2\null }).
So $\operatorname{ext}_1(\phi)$ is a PL flag homeomorphism of $\R^n\times\Delta^p$ over $\Delta^p$ (\lk{definition.13.2.3}{Definition\nobreakspace 13.2.3\null }), and it is flag-compatible (\lk{section*.1476}{Lemma\nobreakspace 13.5.4\null \nobreakspace\textup{{\textup  {(i)}}\null }}).
Strictly increasing functions commute with minima and maxima, so the endpoint values $\operatorname{ext}_1(\phi)_i(\pm(m+1),q)=\ell_{i,m}^\pm(q)$ give the clamping identity for every $0\leq m\leq b$.
\end{proof}

In a nested-box complex, the index $a$ is the directed degree of the pasting family and the index $b$ is the number of strict inclusions $B_{r-1}\boxin B_r$; the simplex $\Delta^p$ parametrizes families of diagrams and boxes.

\begin{definition}[Fixed-cube complexes]
\label{def:emod-fixed-cube-complex}
Let $n\geq0$.
For $n=0$, put $\sNest^{\mathrm{fix}}_{a,b}=\Delta^0$ for all $a,b\geq0$.
For $n\geq1$ and $a,b\geq0$, the $p$-simplices of the \emph{fixed-cube complex} $\sNest^{\mathrm{fix}}_{a,b}$ are the normal families $E\in\Norm_{n,a,p}$ (\lk{definition.13.8.7}{Definition\nobreakspace 13.8.7\null }) on $D_{b+1}$ (\lk{notation.17.1.2}{Notation\nobreakspace 17.1.2\null }) in which each of the cubes $D_1,\ldots,D_b\boxin D_{b+1}$ is collared (\lk{definition.17.1.6}{Definition\nobreakspace 17.1.6\null }).
External operators $\sigma\colon[p']\to[p]$ act by pullback along $\id\times\abs{\sigma}$, and directed operators $\alpha\colon[a']\to[a]$ act by row-refined base change along $\abs{\alpha}\times\id$.
\end{definition}

\begin{definition}[Nested-box complexes]
\label{def:emod-nested-boxes}
Let $n\geq0$.
For $n=0$, put $\sNest_{a,b}=\sNest^I_{a,b}=\Delta^0$ for all $a,b\geq0$.
For $n\geq1$ and $a,b,p\geq0$, we use \lk{construction.17.1.15}{Construction\nobreakspace 17.1.15\null }, \lk{notation.17.1.16}{Notation\nobreakspace 17.1.16\null }, and \lk{definition.17.1.20}{Definition\nobreakspace 17.1.20\null }.
Let $(\sNest_{a,b})_p$ be the set of pairs $(\mathbf B,E)$ consisting of $\mathbf B=(B_0\boxin\cdots\boxin B_b)\in(\operatorname{BoxCh}_b)_p$ and a substratification $E$ of $\angles{B_b}$, stratified by its open faces and rows (\lk{definition.13.2.11}{Definition\nobreakspace 13.2.11\null }, \lk{notation.17.1.16}{Notation\nobreakspace 17.1.16\null }), such that $\phi^*E\in(\sNest^{\mathrm{fix}}_{a,b})_p$ for some chart $\phi\in(\Chart_b^{\mathrm{box}})_p$ lifting $\mathbf B$.
Write $(\sNest^I_{a,b})_p\subseteq(\sNest_{a,b})_p$ for the subset where $\mathbf B\in(\operatorname{BoxCh}_b^I)_p$.
\end{definition}

\begin{lemma}[Chart independence of nested boxes]
\label{lem:emod-chart-independence}
Let $n\geq1$ and $a,b,p\geq0$, and let $(\mathbf B,E)\in(\sNest_{a,b})_p$ (\lk{definition.17.1.21}{Definition\nobreakspace 17.1.21\null }).
Then $\psi^*E\in(\sNest^{\mathrm{fix}}_{a,b})_p$ for every chart $\psi\in(\Chart_b^{\mathrm{box}})_p$ lifting $\mathbf B$.
\end{lemma}
\begin{proof}[prf:emod-chart-independence]
Let $\phi\in(\Chart_b^{\mathrm{box}})_p$ lift $\mathbf B$ with $\phi^*E\in(\sNest^{\mathrm{fix}}_{a,b})_p$.
Put $h=\phi^{-1}\circ\psi$ on $D_{b+1}\times\Delta^p$.
Then $h$ is a coordinatewise strictly increasing jointly PL homeomorphism over $\Delta^p$ satisfying $h(\partial D_{r+1}\times\Delta^p)=\partial D_{r+1}\times\Delta^p$ for every $0\leq r\leq b$, and $\psi^*E=h^*\phi^*E$ (\lk{section*.1381}{Lemma\nobreakspace 13.3.3\null \nobreakspace\textup{{\textup  {(i)}}\null }}).
By \lk{section*.1651}{Lemma\nobreakspace 14.3.6\null \nobreakspace\textup{{\textup  {(i)}}\null }}, $h^*(\phi^*E)\in\Norm_{n,a,p}$ on $D_{b+1}$.
For each $0\leq r<b$, let $\eta_r>0$ be a collar width of $D_{r+1}$ in $\phi^*E$ (\lk{definition.17.1.20}{Definition\nobreakspace 17.1.20\null }).
By uniform continuity of $h$ on the compact set $D_{b+1}\times\Delta^p$, choose $\eta'_r\in(0,1)$ such that $\abs{h_i(y,q)-\epsilon(r+1)}<\eta_r$ whenever $\abs{y-\epsilon(r+1)}<\eta'_r$, for all $1\leq i\leq n$, $\epsilon\in\{-,+\}$, and $q\in\Delta^p$.
Then $h$ maps every face collar $W_{J,\eta'_r}^\epsilon(D_{r+1})\times\Delta^p$ into $W_{J,\eta_r}^\epsilon(D_{r+1})\times\Delta^p$, so $D_{r+1}$ is collared in $h^*(\phi^*E)=\psi^*E$ with width $\eta'_r$ (\lk{lemma.17.1.8}{Lemma\nobreakspace 17.1.8\null }, \lk{section*.2057}{Lemma\nobreakspace 17.1.7\null \nobreakspace\textup{{\textup  {(i)}}\null }}).
Hence $\psi^*E\in(\sNest^{\mathrm{fix}}_{a,b})_p$.
\end{proof}

\begin{lemma}[Base change of collared cubes]
\label{lem:emod-fixed-cube-base-change}
Let $n\geq1$ and $a,b,p\geq0$, let $\alpha\colon[a']\to[a]$ and $\sigma\colon[p']\to[p]$ be maps in $\Delta$, and put $g=\abs{\alpha}\times\abs{\sigma}\colon\DSt{a'}\times\Delta^{p'}\to\DSt{a}\times\Delta^p$.
\begin{enumerate}[label=\textup{(\roman*)}]
  \item\ilb{item:emod-fixed-cube-base-change-collared}
    For every $F\in(\sNest^{\mathrm{fix}}_{a,b})_p$ (\lk{definition.17.1.20}{Definition\nobreakspace 17.1.20\null }), one has $g^*F\in(\sNest^{\mathrm{fix}}_{a',b})_{p'}$.
    If $D_r$ is collared in $F$ with width $\eta$, where $1\leq r\leq b$, then $D_r$ is collared in $g^*F$ with width $\eta$.
  \item\ilb{item:emod-fixed-cube-base-change-charts}
    Let $\phi\in(\Chart_b^{\mathrm{box}})_p$ lift $\mathbf B\in(\operatorname{BoxCh}_b)_p$ (\lk{construction.17.1.15}{Construction\nobreakspace 17.1.15\null }), and let $E$ be a partition of $\angles{B_b}$ refining the rows (\lk{notation.17.1.16}{Notation\nobreakspace 17.1.16\null }).
    Then $\sigma^*\phi$ lifts $\sigma^*\mathbf B$, and
    \[
      (\sigma^*\phi)^*(g^*E)=g^*(\phi^*E),
    \]
    where $g^*E$ is formed on $\angles{\sigma^*B_b}$ by component pullback along $(x,c)\mapsto(x,g(c))$ over each row.
\end{enumerate}
\end{lemma}
\begin{proof}[prf:emod-fixed-cube-base-change]
The map $g$ is PL and row-preserving (\lk{lemma.11.4.9}{Lemma\nobreakspace 11.4.9\null }).
For $0\leq m\leq a'$, let $g_m$ be its restriction to $\Row_m^{a'}\times\Delta^{p'}$.

\emph{Assertion~\lk{section*.2079}{\textup{{\textup  {(i)}}\null }}.}
By \lk{section*.1553}{Theorem\nobreakspace 13.9.1\null \nobreakspace\textup{{\textup  {(iv)}}\null }}, $g^*F$ is normal on $D_{b+1}$.
Let $(J,\epsilon)\in\cF_n$ and $j\in J$, and let $s$ be a segment in direction $x_j$ contained in $W_{J,\eta}^\epsilon(D_r)\times\{c\}$, where $c$ lies in the $m$th row.
Then $(\id\times g_m)(s)$ is the same segment over $g(c)$, and it lies in one member of $F$.
Since $s$ is connected, it lies in one member of $g^*F$, and $D_r$ is collared in $g^*F$ with width $\eta$ (\lk{section*.2057}{Lemma\nobreakspace 17.1.7\null \nobreakspace\textup{{\textup  {(i)}}\null }}).

\emph{Assertion~\lk{section*.2080}{\textup{{\textup  {(ii)}}\null }}.}
The chart $\sigma^*\phi$ is $(y,q')\mapsto\phi(y,\abs{\sigma}(q'))$, so it lifts $\sigma^*\mathbf B$.
Over the $m$th row, both families are the component pullback of $E$ along
\[
  (y,t',q')\longmapsto\bigl(\phi(y,\abs{\sigma}(q')),\,g_m(t',q')\bigr)
\]
(\lk{section*.1381}{Lemma\nobreakspace 13.3.3\null \nobreakspace\textup{{\textup  {(i)}}\null }}).
\end{proof}

\begin{notation}[Inner-box restriction and rescaling on fixed cubes]
\label{not:emod-inner-box-restriction}
Let $n,a\geq0$ and $m\geq1$; we use \lk{notation.17.1.2}{Notation\nobreakspace 17.1.2\null } and \lk{definition.17.1.20}{Definition\nobreakspace 17.1.20\null }.
For $n=0$, put $d_{\mathrm{last}}=\id_{\Delta^0}$.
For $n\geq1$, write $d_{\mathrm{last}}\colon\sNest^{\mathrm{fix}}_{a,m}\to\sNest^{\mathrm{fix}}_{a,m-1}$ for inner-box restriction $E\mapsto E\|_{D_m}$ (\lk{definition.17.1.4}{Definition\nobreakspace 17.1.4\null }, \lk{section*.2064}{Lemma\nobreakspace 17.1.10\null \nobreakspace\textup{{\textup  {(i)}}\null }}).
For $n\geq1$ and $m\geq2$, let $\rho_m\colon D_m\xrightarrow{\cong}D_1$ be $\rho_m(x)=m^{-1}x$, and let $\widetilde\rho_m\colon D_{m+1}\xrightarrow{\cong}D_2$ be the coordinatewise odd PL homeomorphism equal to $\rho_m$ on $D_m$ and affine from $[m,m+1]$ onto $[1,2]$ in each coordinate.
\end{notation}

\begin{lemma}[Inner-box restriction is a Kan fibration]
\label{lem:emod-inner-box-restriction-kan}
Let $n,a\geq0$ and $m\geq1$; we use \lk{definition.17.1.20}{Definition\nobreakspace 17.1.20\null } and \lk{notation.17.1.24}{Notation\nobreakspace 17.1.24\null }.
Then $d_{\mathrm{last}}\colon\sNest^{\mathrm{fix}}_{a,m}\to\sNest^{\mathrm{fix}}_{a,m-1}$ is a Kan fibration between Kan complexes.
For $n\geq1$ and $m\geq2$, the square
\[
  \dg{170}{140.44885pt}{32.92912pt}{33.07906pt}
\]
is a strict pullback of Kan complexes.
\end{lemma}
\begin{proof}[prf:emod-inner-box-restriction-kan]
For $n=0$, every complex is $\Delta^0$.
Assume $n\geq1$.
For a PL map $g$ between external parameters, we write $g^*$ for the pullback along the product of $g$ with the identity of the spatial and directed coordinates.

\emph{Step~1: $d_{\mathrm{last}}$ is a well-defined simplicial map.}
External operators preserve $\sNest^{\mathrm{fix}}_{a,m}$ (\lk{section*.2079}{Lemma\nobreakspace 17.1.23\null \nobreakspace\textup{{\textup  {(i)}}\null }}) and commute with restriction to the open faces of $D_m$ (\lk{section*.1381}{Lemma\nobreakspace 13.3.3\null \nobreakspace\textup{{\textup  {(i)}}\null }}).
Let $E\in(\sNest^{\mathrm{fix}}_{a,m})_p$.
Then $E\|_{D_m}$ is normal on $D_m$ (\lk{section*.2064}{Lemma\nobreakspace 17.1.10\null \nobreakspace\textup{{\textup  {(i)}}\null }}).
Let $1\leq j<m$ and $0<\eta\leq\tfrac12$.
Then $D_j^{+\eta}\subseteq\operatorname{int}(D_m)$, and $E$ and $E\|_{D_m}$ have the same restriction to $\operatorname{int}(D_m)$.
By \lk{section*.2058}{Lemma\nobreakspace 17.1.7\null \nobreakspace\textup{{\textup  {(ii)}}\null }}, $D_j$ is collared in $E$ with width $\eta$ if and only if it is collared in $E\|_{D_m}$ with width $\eta$.

\emph{Step~2: the case $m=1$.}
The complex $\sNest^{\mathrm{fix}}_{a,0}=\Norm_{n,a}$ is Kan by \lk{section*.1581}{Lemma\nobreakspace 13.11.10\null \nobreakspace\textup{{\textup  {(i)}}\null }}.
Let $p\geq1$ and $0\leq i\leq p$, put $K=\abs{\Lambda_i^p}=\bigcup_{\ell\neq i}F_\ell$, let $E_K\colon\Lambda_i^p\to\sNest^{\mathrm{fix}}_{a,1}$ be a horn on $D_2$, and let $E_{\mathrm{in}}\in(\sNest^{\mathrm{fix}}_{a,0})_p$ extend $E_K\|_{D_1}$.
Let $\operatorname{ret}\colon\Delta^p\to K$ and $h\colon\Delta^p\times[0,1]\to\Delta^p$ be the horn retraction and the deformation homotopy of \lk{construction.13.11.3}{Construction\nobreakspace 13.11.3\null }.
By \lk{section*.1581}{Lemma\nobreakspace 13.11.10\null \nobreakspace\textup{{\textup  {(i)}}\null }}, transported along $D^n\cong D_2$, the family $E_0=\operatorname{ret}^*E_K$ is normal on $D_2$ and extends $E_K$.

Let $\eta_0\in(0,\tfrac14)$ be the minimum of $\tfrac18$ and the $D_1$-collar widths of the facets $E_K|_{F_\ell}$ with $\ell\neq i$.
Let $(J,\epsilon)\in\cF_n$ and $j\in J$, and let $\sigma$ be a segment in direction $x_j$ contained in $W_{J,\eta_0}^\epsilon(D_1)\times\{(t,q)\}$.
Since $\operatorname{ret}(q)$ lies in some facet $F_\ell$ with $\ell\neq i$, the corresponding segment over $(t,\operatorname{ret}(q))$ lies in one member of $E_K$.
Hence the connected set $\sigma$ lies in one member of $E_0$, and $D_1$ is collared in $E_0$ with width $\eta_0$ (\lk{lemma.17.1.7}{Lemma\nobreakspace 17.1.7\null }).
By \lk{lemma.17.1.10}{Lemma\nobreakspace 17.1.10\null }, $E_0$ has a two-sided normal collar of width $\eta_0$ around $\partial D_1$ (\lk{definition.13.11.14}{Definition\nobreakspace 13.11.14\null }).

We show that $E_0\|_{D_1}=\operatorname{ret}^*(E_{\mathrm{in}}|_K)$.
Both $E_0\|_{D_1}$ and $E_{\mathrm{in}}$ are normal on $D_1$ and restrict to $(E_K|_{F_\ell})\|_{D_1}$ over every facet $F_\ell$ with $\ell\neq i$.
These facets share the vertex $e_i$.
By \lk{section*.1556}{Proposition\nobreakspace 13.10.1\null \nobreakspace\textup{{\textup  {(i)}}\null }} at $e_i$, every member of either family over $K$ is the union, over $\ell\neq i$, of the members over $F_\ell$ with the same fibre over $e_i$.
Hence $(E_0\|_{D_1})|_K=E_{\mathrm{in}}|_K$.
Since $\operatorname{ret}\circ\operatorname{ret}=\operatorname{ret}$, we have $E_0=\operatorname{ret}^*(E_0|_K)$, and the claim follows by restriction to the open faces of $D_1$ (\lk{section*.1381}{Lemma\nobreakspace 13.3.3\null \nobreakspace\textup{{\textup  {(i)}}\null }}).

Put $\widetilde E_{\mathrm{in}}=h^*E_{\mathrm{in}}\in\Norm_{n,a}(\Delta^p\times[0,1])$ (\lk{section*.1553}{Theorem\nobreakspace 13.9.1\null \nobreakspace\textup{{\textup  {(iv)}}\null }}).
Since $h$ is a homotopy from $\operatorname{ret}$ to $\id_{\Delta^p}$ relative to $K$ (\lk{lemma.13.11.4}{Lemma\nobreakspace 13.11.4\null }),
\[
  \widetilde E_{\mathrm{in}}|_{s=0}=E_0\|_{D_1},
  \qquad
  \widetilde E_{\mathrm{in}}|_{s=1}=E_{\mathrm{in}},
  \qquad
  \widetilde E_{\mathrm{in}}|_{D_1\times\DSt{a}\times K\times[0,1]}=(E_0\|_{D_1})|_{D_1\times\DSt{a}\times K}\times[0,1].
\]
Restriction to the closed faces gives the same identities for the boundary profiles.
By \lk{section*.1603}{Lemma\nobreakspace 13.11.19\null \nobreakspace\textup{{\textup  {(i)}}\null }} and \lk{section*.1608}{Lemma\nobreakspace 13.11.19\null \nobreakspace\textup{{\textup  {(vi)}}\null }}, applied to $E_0$ and $\widetilde E_{\mathrm{in}}$ with $S=\DSt{a}\times K$, there is $\mathcal E\in\Norm_{n,a}(\Delta^p\times[0,1])$ on $D_2$ such that:
\begin{enumerate}[label=\textup{(\arabic*)}]
  \item $\mathcal E\|_{D_1}=\widetilde E_{\mathrm{in}}$, and $\mathcal E$ has a two-sided normal collar around $\partial D_1$, so $D_1$ is collared in $\mathcal E$ (\lk{lemma.17.1.10}{Lemma\nobreakspace 17.1.10\null });
  \item $\mathcal E|_{D_2\times\DSt{a}\times K\times[0,1]}=E_K\times[0,1]$.
\end{enumerate}
Its endpoint $\mathcal E|_{s=1}\in(\sNest^{\mathrm{fix}}_{a,1})_p$ extends $E_K$ and restricts to $E_{\mathrm{in}}$ on $D_1$.

\emph{Step~3: the square for $m\geq2$.}
By \lk{section*.1651}{Lemma\nobreakspace 14.3.6\null \nobreakspace\textup{{\textup  {(i)}}\null }}, $(\widetilde\rho_m)_*$ is a bijection from normal families on $D_{m+1}$ to normal families on $D_2$.
It commutes with external operators, and since $\widetilde\rho_m|_{D_m}=\rho_m$, every normal family $E$ on $D_{m+1}$ satisfies
\[
  \bigl((\widetilde\rho_m)_*E\bigr)\|_{D_1}=(\rho_m)_*(E\|_{D_m}).
\]
In each coordinate, $\widetilde\rho_m$ and its inverse are PL with slopes at most $m$, and they match the endpoints $\pm m$ and $\pm1$.
By \lk{lemma.17.1.8}{Lemma\nobreakspace 17.1.8\null }, $D_m$ is therefore collared in $E$ if and only if $D_1$ is collared in $(\widetilde\rho_m)_*E$.
Hence the square is defined and commutes.

Let $F\in(\sNest^{\mathrm{fix}}_{a,1})_p$ and $G\in(\sNest^{\mathrm{fix}}_{a,m-1})_p$ satisfy $F\|_{D_1}=(\rho_m)_*G$.
There is exactly one normal family $E$ on $D_{m+1}$ with $(\widetilde\rho_m)_*E=F$.
The cube $D_m$ is collared in $E$, and $E\|_{D_m}=G$.
By Step~1, the cubes $D_1,\ldots,D_{m-1}$ are collared in $E$.
So $E\in(\sNest^{\mathrm{fix}}_{a,m})_p$, and the square is a strict pullback in $\sSet$.

By Step~2, its bottom map is a Kan fibration, so its top map $d_{\mathrm{last}}$ is a Kan fibration.
By induction on $m$, starting from the Kan complex $\sNest^{\mathrm{fix}}_{a,0}$, every $\sNest^{\mathrm{fix}}_{a,m}$ is Kan.
\end{proof}

\begin{lemma}[Box charts are contractible over moving box chains]
\label{lem:emod-box-charts-contractible}
For all $n\geq1$ and $b\geq0$, both $\Chart_b^{\mathrm{box}}\to\operatorname{BoxCh}_b$ and $\Chart_b^{\mathrm{box},I}\to\operatorname{BoxCh}_b^I$ (\lk{construction.17.1.15}{Construction\nobreakspace 17.1.15\null }) are trivial Kan fibrations between contractible Kan complexes.
\end{lemma}
\begin{proof}[prf:emod-box-charts-contractible]
By \lk{section*.2076}{Construction\nobreakspace 17.1.15\null \nobreakspace\textup{{\textup  {(3)}}\null }}, $\Chart_b^{\mathrm{box},I}\to\operatorname{BoxCh}_b^I$ is the $n$-fold product of $\Chart_{2b+1}\to\operatorname{List}_{2b+1}$, hence a trivial Kan fibration between contractible Kan complexes by \lk{section*.1674}{Lemma\nobreakspace 14.4.3\null \nobreakspace\textup{{\textup  {(iii)}}\null }}.
For a lifting problem $\partial\Delta^p\to\Chart_b^{\mathrm{box}}$ over $\Delta^p\to\operatorname{BoxCh}_b$, compactness of $\Delta^p$ places all endpoints and chart images in $[-M,M]^n$ for some $M>0$; rescaling $[-M,M]\cong[0,1]$ reduces it to $\Chart_b^{\mathrm{box},I}\to\operatorname{BoxCh}_b^I$, proving that $\Chart_b^{\mathrm{box}}\to\operatorname{BoxCh}_b$ is a trivial Kan fibration.
For a lifting problem $\partial\Delta^p\to\operatorname{BoxCh}_b$ over $\Delta^p\to\Delta^0$, the same compactness bound and rescaling reduce it to $\operatorname{BoxCh}_b^I\to\Delta^0$, proving that $\operatorname{BoxCh}_b$, and hence $\Chart_b^{\mathrm{box}}$, is a contractible Kan complex.
\end{proof}

\begin{proposition}[Nested-box complexes are Kan and equivalent to fixed-cube complexes]
\label{prop:emod-fixed-cube-model}
For all $n,a,b\geq0$, the simplicial sets $\sNest_{a,b}$ and $\sNest^I_{a,b}$ (\lk{definition.17.1.21}{Definition\nobreakspace 17.1.21\null }, with external operators acting by pullback) are Kan complexes, and the inclusions
\[
  \sNest^{\mathrm{fix}}_{a,b}\xrightarrow{\ \simeq\ }\sNest_{a,b}\xleftarrow{\ \simeq\ }\sNest^I_{a,b}
\]
are weak equivalences.
\end{proposition}
\begin{proof}[prf:emod-fixed-cube-model]
For $n=0$, every complex is $\Delta^0$.
Assume $n\geq1$.
Let $\sigma\colon[p']\to[p]$, let $(\mathbf B,E)\in(\sNest_{a,b})_p$, and let $\phi$ be a chart lifting $\mathbf B$ with $\phi^*E\in(\sNest^{\mathrm{fix}}_{a,b})_p$.
By \lk{lemma.17.1.23}{Lemma\nobreakspace 17.1.23\null }, $\sigma^*\phi$ lifts $\sigma^*\mathbf B$, and $(\sigma^*\phi)^*(\sigma^*E)=\sigma^*(\phi^*E)\in(\sNest^{\mathrm{fix}}_{a,b})_{p'}$.
Hence external pullback preserves $\sNest_{a,b}$ and $\sNest^I_{a,b}$.
By \lk{lemma.17.1.22}{Lemma\nobreakspace 17.1.22\null }, the assignment $(\mathbf B,E,\phi)\mapsto(\phi^*E,\phi)$ gives strict simplicial isomorphisms
\[
  \sNest_{a,b}\mathop{\times}_{\operatorname{BoxCh}_b}\Chart_b^{\mathrm{box}}\;\cong\;\sNest^{\mathrm{fix}}_{a,b}\times\Chart_b^{\mathrm{box}},
  \qquad
  \sNest^I_{a,b}\mathop{\times}_{\operatorname{BoxCh}_b^I}\Chart_b^{\mathrm{box},I}\;\cong\;\sNest^{\mathrm{fix}}_{a,b}\times\Chart_b^{\mathrm{box},I}.
\]
By \lk{lemma.17.1.26}{Lemma\nobreakspace 17.1.26\null } and stability of trivial Kan fibrations under pullback (\lk{proposition.A.9.10}{Proposition\nobreakspace A.9.10\null }), the projections onto $\sNest_{a,b}$ and $\sNest^I_{a,b}$ are trivial Kan fibrations.
Since $\sNest^{\mathrm{fix}}_{a,b}\times\Chart_b^{\mathrm{box}}$ and $\sNest^{\mathrm{fix}}_{a,b}\times\Chart_b^{\mathrm{box},I}$ are Kan complexes (\lk{lemma.17.1.25}{Lemma\nobreakspace 17.1.25\null }, \lk{lemma.17.1.26}{Lemma\nobreakspace 17.1.26\null }), lifting horns along these trivial Kan fibrations shows that $\sNest_{a,b}$ and $\sNest^I_{a,b}$ are Kan complexes.
Since $\Chart_b^{\mathrm{box},I}\subseteq\Chart_b^{\mathrm{box}}$ and $\{\id_{D_{b+1}}\}\subseteq\Chart_b^{\mathrm{box}}$ are weak equivalences, two-out-of-three gives $\sNest^{\mathrm{fix}}_{a,b}\xrightarrow{\simeq}\sNest_{a,b}\xleftarrow{\simeq}\sNest^I_{a,b}$.
\end{proof}

\begin{lemma}[Charts transfer collars between cubes and boxes]
\label{lem:emod-chart-collar-transfer}
Let $n\geq1$ and $a,b,p\geq0$, put $X=\DSt{a}\times\Delta^p$, let $\phi\in(\Chart_b^{\mathrm{box}})_p$ lift $\mathbf B=(B_0\boxin\cdots\boxin B_b)\in(\operatorname{BoxCh}_b)_p$ (\lk{construction.17.1.15}{Construction\nobreakspace 17.1.15\null }), and set $\Phi(y,t,q)=(\phi(y,q),t,q)$ on $D_{b+1}\times X$ and $\widehat\Phi(y,t,q)=(\operatorname{ext}_1(\phi)(y,q),t,q)$ on $\R^n\times X$ (\lk{construction.17.1.18}{Construction\nobreakspace 17.1.18\null }).
For a partition of $D_{b+1}\times X$ or $\R^n\times X$ that need not be normal or flagged-stratified, being collared means that the condition of \lk{definition.17.1.6}{Definition\nobreakspace 17.1.6\null } holds.
\begin{enumerate}[label=\textup{(\roman*)}]
  \item\ilb{item:emod-chart-collar-transfer-inner}
    Let $E$ be a partition of $\angles{B_b}$ (\lk{notation.17.1.16}{Notation\nobreakspace 17.1.16\null }) and let $0\leq r<b$.
    Then $D_{r+1}$ is collared in $\Phi^*E$ if and only if there exists $\eta>0$ such that $B_r(q)^{+\eta}\subseteq\operatorname{int}(B_b(q))$ for every $q\in\Delta^p$ and $B_r$ is fibrewise collared in $E$ with width $\eta$ (\lk{definition.17.1.17}{Definition\nobreakspace 17.1.17\null }).
  \item\ilb{item:emod-chart-collar-transfer-global}
    Let $E$ be a partition of a subset $U\subseteq\R^n\times X$ and let $0\leq r\leq b$.
    Then $B_r$ is fibrewise collared in $E$ if and only if the constant moving box $D_{r+1}$ is fibrewise collared in the partition $\widehat\Phi^*E$ of $\widehat\Phi^{-1}(U)$, and in this case $D_{r+1}$ is fibrewise collared in $\widehat\Phi^*E$ with some width $\eta'\in(0,\tfrac12)$.
    If moreover $U=\R^n\times X$, then $D_{r+1}$ is collared in $\widehat\Phi^*E$ with width $\eta'$.
\end{enumerate}
\end{lemma}
\begin{proof}[prf:emod-chart-collar-transfer]
Write $B_r(q)=\prod_{i=1}^n[\ell_{i,r}^-(q),\ell_{i,r}^+(q)]$ and $h_{i,q}=\operatorname{ext}_1(\phi)_i(-,q)$.
Every $h_{i,q}$ is an increasing homeomorphism of $\R$ with $h_{i,q}(\pm(r+1))=\ell_{i,r}^\pm(q)$ for $0\leq r\leq b$, and $h_{i,q}(y)$ and $h_{i,q}^{-1}(z)$ are continuous in $(y,q)$ and $(z,q)$ (\lk{construction.17.1.15}{Construction\nobreakspace 17.1.15\null }, \lk{lemma.17.1.19}{Lemma\nobreakspace 17.1.19\null }).

\emph{Assertion~\lk{section*.2086}{\textup{{\textup  {(ii)}}\null }}.}
Put $H=\widehat\Phi^*E$.
At a fixed point $(t,q)\in X$, both $\widehat\Phi$ and its inverse map segments in direction $x_i$ onto segments in direction $x_i$.
A segment $s\subseteq\widehat\Phi^{-1}(U)$ lies in one member of $H$ if and only if $\widehat\Phi(s)$ lies in one member of $E$, because $s$ is connected and the members of $H$ are the connected components of the preimages of the members of $E$.
By \lk{section*.2057}{Lemma\nobreakspace 17.1.7\null \nobreakspace\textup{{\textup  {(i)}}\null }}, it therefore suffices to compare the face collars.

Suppose that $B_r$ is fibrewise collared in $E$ with width $\eta$.
By uniform continuity on $[-(b+2),b+2]\times\Delta^p$, there is $\eta'\in(0,\tfrac12)$ such that $\abs{h_{i,q}(y)-\ell_{i,r}^\pm(q)}<\eta$ whenever $\abs{y\mp(r+1)}<\eta'$, for all $1\leq i\leq n$ and $q\in\Delta^p$.
By \lk{section*.2061}{Lemma\nobreakspace 17.1.8\null \nobreakspace\textup{{\textup  {(ii)}}\null }}, $\widehat\Phi$ maps $W_{J,\eta'}^\epsilon(D_{r+1})\times\{(t,q)\}$ into $W_{J,\eta}^\epsilon(B_r(q))\times\{(t,q)\}$ for every face $(J,\epsilon)\in\cF_n$ and every $(t,q)\in X$.
Hence $D_{r+1}$ is fibrewise collared in $H$ with width $\eta'$.
If $U=\R^n\times X$, then $H$ is $J$-invariant on $W_{J,\eta'}^\epsilon(D_{r+1})\times X$ for every face $(J,\epsilon)$, so $D_{r+1}$ is collared in $H$ with width $\eta'$.

Conversely, suppose that $D_{r+1}$ is fibrewise collared in $H$ with width $\eta'$.
Put $M=1+\max\abs{\ell_{i,r}^\pm(q)}$, where the maximum is over $1\leq i\leq n$, both signs, and $q\in\Delta^p$.
By uniform continuity on $[-M,M]\times\Delta^p$, there is $\eta\in(0,1)$ such that $\abs{h_{i,q}^{-1}(z)\mp(r+1)}<\eta'$ whenever $\abs{z-\ell_{i,r}^\pm(q)}<\eta$, for all $1\leq i\leq n$ and $q\in\Delta^p$.
By \lk{section*.2061}{Lemma\nobreakspace 17.1.8\null \nobreakspace\textup{{\textup  {(ii)}}\null }} over the single point $(t,q)$, $\widehat\Phi^{-1}$ maps $W_{J,\eta}^\epsilon(B_r(q))\times\{(t,q)\}$ into $W_{J,\eta'}^\epsilon(D_{r+1})\times\{(t,q)\}$.
Hence $B_r$ is fibrewise collared in $E$ with width $\eta$.

\emph{Assertion~\lk{section*.2085}{\textup{{\textup  {(i)}}\null }}.}
For $U=\angles{B_b}$ we have $\widehat\Phi^{-1}(U)=D_{b+1}\times X$ and $\widehat\Phi^*E=\Phi^*E$.
If $B_r$ is fibrewise collared in $E$, then~\lk{section*.2086}{\textup{{\textup  {(ii)}}\null }} gives a width $\eta'<\tfrac12$ for $D_{r+1}$, and $D_{r+1}^{+\eta'}\subseteq\operatorname{int}(D_{b+1})$ because $r<b$.
Hence $D_{r+1}$ is collared in $\Phi^*E$.

Conversely, suppose that $D_{r+1}$ is collared in $\Phi^*E$.
Then~\lk{section*.2086}{\textup{{\textup  {(ii)}}\null }} gives a width $\eta$ with which $B_r$ is fibrewise collared in $E$.
The functions $\ell_{i,r}^--\ell_{i,b}^-$ and $\ell_{i,b}^+-\ell_{i,r}^+$ are positive and continuous on the compact simplex $\Delta^p$.
After decreasing $\eta$ below their minimum (\lk{lemma.17.1.9}{Lemma\nobreakspace 17.1.9\null }), we have $B_r(q)^{+\eta}\subseteq\operatorname{int}(B_b(q))$ for every $q\in\Delta^p$.
\end{proof}

\begin{lemma}[Collared chains are strict simplices]
\label{lem:emod-collared-chain-strict}
Let $n\geq1$ and $a,b,p\geq0$, and let $\mathbf B=(B_0\boxin\cdots\boxin B_b)\in(\operatorname{BoxCh}_b)_p$ (\lk{definition.17.1.21}{Definition\nobreakspace 17.1.21\null }, \lk{definition.17.1.17}{Definition\nobreakspace 17.1.17\null }).
\begin{enumerate}[label=\textup{(\roman*)}]
  \item\ilb{item:emod-collared-chain-strict-strictness-detected-uniform-inner-collars}
    Let $E$ be a substratification of $\angles{B_b}$ (\lk{notation.17.1.16}{Notation\nobreakspace 17.1.16\null }).
    Then $(\mathbf B,E)\in(\sNest_{a,b})_p$ if and only if $((B_b),E)\in(\sNest_{a,0})_p$ and there exists $\eta>0$ such that, for every $0\leq r<b$ and every $q\in\Delta^p$, $B_r(q)^{+\eta}\subseteq\operatorname{int}(B_b(q))$ and $B_r$ is fibrewise collared in $E$ with width $\eta$.
  \item\ilb{item:emod-collared-chain-strict-fibrewise-collars-give-box-chains}
    Let $E$ be a flagged-stratified family over $\DSt{a}\times\Delta^p$ (\lk{definition.13.2.25}{Definition\nobreakspace 13.2.25\null }) in which $B_0,\ldots,B_b$ are fibrewise collared with a common width $\eta>0$.
    Then $(\mathbf B,E\|_{B_b})\in(\sNest_{a,b})_p$ (\lk{notation.17.1.16}{Notation\nobreakspace 17.1.16\null }).
\end{enumerate}
\end{lemma}
\begin{proof}[prf:emod-collared-chain-strict]
\emph{Assertion~\lk{section*.2088}{\textup{{\textup  {(i)}}\null }}.}
Suppose $(\mathbf B,E)\in(\sNest_{a,b})_p$, and let $\phi\in(\Chart_b^{\mathrm{box}})_p$ lift $\mathbf B$ with $\phi^*E\in(\sNest^{\mathrm{fix}}_{a,b})_p$.
The chart $\psi(y,q)=\phi((b+1)y,q)$ lies in $(\Chart_0^{\mathrm{box}})_p$ and lifts $B_b$.
Because $\psi^*E$ is the pullback of $\phi^*E$ along $y\mapsto(b+1)y$ (\lk{section*.1381}{Lemma\nobreakspace 13.3.3\null \nobreakspace\textup{{\textup  {(i)}}\null }}), \lk{section*.1651}{Lemma\nobreakspace 14.3.6\null \nobreakspace\textup{{\textup  {(i)}}\null }} gives $\psi^*E\in\Norm_{n,a,p}=(\sNest^{\mathrm{fix}}_{a,0})_p$, so $((B_b),E)\in(\sNest_{a,0})_p$.
For each $0\leq r<b$, \lk{section*.2085}{Lemma\nobreakspace 17.1.28\null \nobreakspace\textup{{\textup  {(i)}}\null }} gives $\eta_r>0$ with $B_r(q)^{+\eta_r}\subseteq\operatorname{int}(B_b(q))$ and $B_r$ fibrewise collared in $E$ with width $\eta_r$; taking $\eta=\min_{0\leq r<b}\eta_r$ (when $b\geq1$) yields the uniform width (\lk{lemma.17.1.9}{Lemma\nobreakspace 17.1.9\null }).

Conversely, suppose $((B_b),E)\in(\sNest_{a,0})_p$ is certified by $\psi\in(\Chart_0^{\mathrm{box}})_p$ and $\eta>0$ is as stated.
By \lk{lemma.17.1.26}{Lemma\nobreakspace 17.1.26\null }, choose $\phi\in(\Chart_b^{\mathrm{box}})_p$ lifting $\mathbf B$.
The map $h(y,q)=(\psi(-,q)^{-1}(\phi(y,q)),q)$ is a coordinatewise strictly increasing jointly PL homeomorphism $D_{b+1}\times\Delta^p\xrightarrow{\cong}D_1\times\Delta^p$ over $\Delta^p$, so $\phi^*E=h^*\psi^*E\in\Norm_{n,a,p}$ on $D_{b+1}$ (\lk{section*.1381}{Lemma\nobreakspace 13.3.3\null \nobreakspace\textup{{\textup  {(i)}}\null }}, \lk{section*.1651}{Lemma\nobreakspace 14.3.6\null \nobreakspace\textup{{\textup  {(i)}}\null }}).
For every $0\leq r<b$, \lk{section*.2085}{Lemma\nobreakspace 17.1.28\null \nobreakspace\textup{{\textup  {(i)}}\null }} shows that $D_{r+1}$ is collared in $\phi^*E$.
Thus $\phi^*E\in(\sNest^{\mathrm{fix}}_{a,b})_p$ and $(\mathbf B,E)\in(\sNest_{a,b})_p$.

\emph{Assertion~\lk{section*.2089}{\textup{{\textup  {(ii)}}\null }}.}
Choose $\phi\in(\Chart_b^{\mathrm{box}})_p$ lifting $\mathbf B$ (\lk{lemma.17.1.26}{Lemma\nobreakspace 17.1.26\null }), and set $\widehat\Phi(y,t,q)=(\operatorname{ext}_1(\phi)(y,q),t,q)$ (\lk{construction.17.1.18}{Construction\nobreakspace 17.1.18\null }).
By \lk{lemma.17.1.19}{Lemma\nobreakspace 17.1.19\null }, \lk{section*.1383}{Lemma\nobreakspace 13.3.3\null \nobreakspace\textup{{\textup  {(iii)}}\null }}, and \lk{proposition.13.5.3}{Proposition\nobreakspace 13.5.3\null }, $\widetilde E=\widehat\Phi^*E$ is a flagged-stratified family over $\DSt{a}\times\Delta^p$.
By \lk{section*.2086}{Lemma\nobreakspace 17.1.28\null \nobreakspace\textup{{\textup  {(ii)}}\null }}, there exists $\eta'\in(0,\tfrac12)$ such that $D_{r+1}$ is collared in $\widetilde E$ with width $\eta'$ for every $0\leq r\leq b$.
By \lk{section*.2064}{Lemma\nobreakspace 17.1.10\null \nobreakspace\textup{{\textup  {(i)}}\null }} for $\widetilde E$ and $D_{b+1}$, we have $\widetilde E\|_{D_{b+1}}\in\Norm_{n,a,p}$.
Because $\widehat\Phi$ maps $D_{b+1}\times\DSt{a}\times\Delta^p$ homeomorphically onto $\angles{B_b}$ and the faces of $D_{b+1}$ onto those of $B_b$, we have $\widetilde E\|_{D_{b+1}}=\phi^*(E\|_{B_b})$ (\lk{section*.1381}{Lemma\nobreakspace 13.3.3\null \nobreakspace\textup{{\textup  {(i)}}\null }}).
For every $1\leq r\leq b$, the face collars of width $\eta'<\tfrac12$ of $D_r$ lie in $U=\operatorname{int}(D_{b+1})\times\DSt{a}\times\Delta^p$, on which $\phi^*(E\|_{B_b})$ restricts to $\widetilde E|_U$, so $D_r$ is collared in $\phi^*(E\|_{B_b})$ with width $\eta'$ (\lk{section*.2058}{Lemma\nobreakspace 17.1.7\null \nobreakspace\textup{{\textup  {(ii)}}\null }}).
Thus $\phi^*(E\|_{B_b})\in(\sNest^{\mathrm{fix}}_{a,b})_p$, and therefore $(\mathbf B,E\|_{B_b})\in(\sNest_{a,b})_p$.
\end{proof}

Let $E$ be a flagged-stratified family over $\DSt{a}\times\Delta^p$.
When $\mathbf B$ is constant and every $B_r$ is collared in $E$ with width $\eta_r>0$, each $B_r$ is fibrewise collared in $E$ with the common width $\min_{0\leq r\leq b}\eta_r$ (\lk{section*.2057}{Lemma\nobreakspace 17.1.7\null \nobreakspace\textup{{\textup  {(i)}}\null }}, \lk{lemma.17.1.9}{Lemma\nobreakspace 17.1.9\null }), so \lk{section*.2089}{Lemma\nobreakspace 17.1.29\null \nobreakspace\textup{{\textup  {(ii)}}\null }} applies.

\begin{lemma}[Nested-box complexes form a functor $\Delta^{\op}\times\Delta_{\inj}^{\op}\to\sSet$]
\label{lem:emod-nested-boxes-functor}
Let $n\geq0$, and use \lk{definition.17.1.21}{Definition\nobreakspace 17.1.21\null }.
External operators $\sigma\colon[p']\to[p]$ acting by pullback along $\abs{\sigma}$, directed operators $\alpha\colon[a']\to[a]$ acting by row-refined base change along $\abs{\alpha}$, and injective nesting operators $\theta\colon[b']\to[b]$ in $\Delta_{\inj}$ acting by
\[
  \theta^*(\mathbf B,E)=\bigl((B_{\theta(0)}\boxin\cdots\boxin B_{\theta(b')}),\,E\|_{B_{\theta(b')}}\bigr)
\]
preserve $\sNest$ and $\sNest^I$ and define functors $\sNest,\sNest^I\colon\Delta^{\op}\times\Delta_{\inj}^{\op}\to\sSet$.
\end{lemma}
\begin{proof}[prf:emod-nested-boxes-functor]
For $n=0$, both functors are constant at $\Delta^0$.
Assume $n\geq1$, let $(\mathbf B,E)\in(\sNest_{a,b})_p$, and let $\phi\in(\Chart_b^{\mathrm{box}})_p$ lift $\mathbf B$ with $F=\phi^*E\in(\sNest^{\mathrm{fix}}_{a,b})_p$.

\emph{Step~1: external and directed operators.}
Let $\alpha\colon[a']\to[a]$ and $\sigma\colon[p']\to[p]$ be maps in $\Delta$, and put $g=\abs{\alpha}\times\abs{\sigma}$.
By \lk{lemma.17.1.23}{Lemma\nobreakspace 17.1.23\null }, $\sigma^*\phi$ lifts $\sigma^*\mathbf B$, and $(\sigma^*\phi)^*(g^*E)=g^*F$ lies in $(\sNest^{\mathrm{fix}}_{a',b})_{p'}$.
The members of $g^*E$ are connected, so $g^*E$ is the transport of $g^*F$ along $\sigma^*\phi$, and it is a substratification of $\angles{\sigma^*B_b}$ (\lk{section*.1383}{Lemma\nobreakspace 13.3.3\null \nobreakspace\textup{{\textup  {(iii)}}\null }}).
Hence $(\sigma^*\mathbf B,g^*E)\in(\sNest_{a',b})_{p'}$, and this simplex lies in $\sNest^I$ if $(\mathbf B,E)$ does.

\emph{Step~2: nesting operators.}
Let $\theta\colon[b']\to[b]$ be injective in $\Delta_{\inj}$, and put $r=\theta(b')$.
The restriction $\phi_r$ of $\phi$ to $D_{r+1}\times\Delta^p$ maps the open faces of $D_{r+1}$ onto those of $B_r$, so $\phi_r^*(E\|_{B_r})=F\|_{D_{r+1}}$ (\lk{section*.1381}{Lemma\nobreakspace 13.3.3\null \nobreakspace\textup{{\textup  {(i)}}\null }}).
This family is normal on $D_{r+1}$, by \lk{section*.2064}{Lemma\nobreakspace 17.1.10\null \nobreakspace\textup{{\textup  {(i)}}\null }} for $r<b$ and because $F\|_{D_{b+1}}=F$ for $r=b$.
Rescaling $\phi_r$ by $y\mapsto(r+1)y$ gives a chart in $(\Chart_0^{\mathrm{box}})_p$ lifting $B_r$, so $((B_r),E\|_{B_r})\in(\sNest_{a,0})_p$.

By \lk{section*.2088}{Lemma\nobreakspace 17.1.29\null \nobreakspace\textup{{\textup  {(i)}}\null }} for $(\mathbf B,E)$, there is $\eta>0$ such that every $B_{\theta(m)}$ with $0\leq m<b'$ is fibrewise collared in $E$ with width $\eta$.
Since $B_{\theta(m)}(q)\boxin B_r(q)$ and $\Delta^p$ is compact, we may decrease $\eta$ so that $B_{\theta(m)}(q)^{+\eta}\subseteq\operatorname{int}(B_r(q))$ for all $m<b'$ and $q\in\Delta^p$.
The families $E$ and $E\|_{B_r}$ agree on $\operatorname{int}\angles{B_r}$, so every such $B_{\theta(m)}$ is fibrewise collared in $E\|_{B_r}$ with width $\eta$ (\lk{section*.2058}{Lemma\nobreakspace 17.1.7\null \nobreakspace\textup{{\textup  {(ii)}}\null }}).
Hence $\theta^*(\mathbf B,E)\in(\sNest_{a,b'})_p$ by \lk{section*.2088}{Lemma\nobreakspace 17.1.29\null \nobreakspace\textup{{\textup  {(i)}}\null }}, and $\theta^*$ preserves $\sNest^I$.

\emph{Step~3: the operator identities.}
On chains, the operators act by precomposition with $\abs{\sigma}$ and by selection of boxes, so the identities hold there.
For the partitions, consider one row and one open face of the outer box at the end of a composite.
The map underlying each operator in the composite sends this piece into one row and into one open face of the preceding outer box, possibly its interior.
By \lk{section*.1381}{Lemma\nobreakspace 13.3.3\null \nobreakspace\textup{{\textup  {(i)}}\null }}, both sides of each identity are therefore given on this piece by component pullback of $E$ along the same map $(x,c)\mapsto(x,g(c))$.
Both sides refine the rows and open faces, so they coincide.
Identity operators fix $E$, because its members are connected and refine the rows and open faces.
\end{proof}

\begin{notation}[Geometric nested-box spaces and cluster boundary restriction]
\label{not:emod-nested-box-space}
Let $n\geq0$.
By \lk{lemma.17.1.30}{Lemma\nobreakspace 17.1.30\null }, realization defines the functor of \emph{geometric nested-box spaces}
\[
  \NestR{n}\colon\Delta^{\op}\times\Delta_{\inj}^{\op}\longrightarrow\Spa,
  \qquad
  \NestR{n}[a,b]=\abs{\sNest_{a,b}}.
\]
For $n\geq1$ and $a,k\geq0$, let $\partial_{\mathrm{cl}}\colon\NestR{n}[a,k]\to\partial\PastR{n}_a$ be the composite in $\Spa$
\[
  \NestR{n}[a,k]
  \xleftarrow{\;\simeq\;}\abs{\sNest^{\mathrm{fix}}_{a,k}}
  \longrightarrow\abs{\Norm_{n,a}}
  \xrightarrow{\;\partial\;}\abs{\ProfOp_{n,a}}
  \cong\partial\PastR{n}_a.
\]
Here the first map is the inclusion of \lk{proposition.17.1.27}{Proposition\nobreakspace 17.1.27\null }, the second is pullback along the affine homeomorphism $D^n\cong D_{k+1}$, the third is the boundary map of \lk{definition.13.8.14}{Definition\nobreakspace 13.8.14\null }, and the last is the isomorphism of \lk{corollary.13.9.4}{Corollary\nobreakspace 13.9.4\null }.
\end{notation}

\begin{construction}[Outward continuation of a moving nested box]
\label{con:emod-moving-outward-continuation}
Let $n\geq1$ and $a,b,p\geq0$, and let $(\mathbf B,E)\in(\sNest_{a,b})_p$ (\lk{definition.17.1.21}{Definition\nobreakspace 17.1.21\null }).
Choose a box chart $\phi\in(\Chart_b^{\mathrm{box}})_p$ lifting $\mathbf B$ (\lk{lemma.17.1.26}{Lemma\nobreakspace 17.1.26\null }), and put $\widehat\Phi(y,t,q)=(\operatorname{ext}_1(\phi)(y,q),t,q)$ (\lk{construction.17.1.18}{Construction\nobreakspace 17.1.18\null }).
The \emph{outward continuation} of $E$ is the partition of $\R^n\times\DSt{a}\times\Delta^p$ defined by
\[
  \operatorname{ext}(E)=\widehat\Phi_*\operatorname{ext}(\phi^*E)
\]
(\lk{construction.17.1.12}{Construction\nobreakspace 17.1.12\null }).
If $\psi\in(\Chart_b^{\mathrm{box}})_p$ is another chart lifting $\mathbf B$, then $h=\operatorname{ext}_1(\phi)^{-1}\circ\operatorname{ext}_1(\psi)$ is a coordinatewise strictly increasing homeomorphism of $\R^n\times\Delta^p$ over $\Delta^p$ preserving $D_{b+1}\times\Delta^p$ with $(h|_{D_{b+1}\times\Delta^p}\times\id_{\DSt{a}})^*\phi^*E=\psi^*E$, so \lk{section*.2069}{Lemma\nobreakspace 17.1.13\null \nobreakspace\textup{{\textup  {(ii)}}\null }} gives $(h\times\id_{\DSt{a}})^*\operatorname{ext}(\phi^*E)=\operatorname{ext}(\psi^*E)$; hence $\operatorname{ext}(E)$ does not depend on $\phi$, agrees with \lk{construction.17.1.12}{Construction\nobreakspace 17.1.12\null } when $B_b$ is constant, and satisfies $\operatorname{ext}(E)\|_{B_b}=E$ (\lk{section*.2068}{Lemma\nobreakspace 17.1.13\null \nobreakspace\textup{{\textup  {(i)}}\null }}).
\end{construction}

\begin{lemma}[Outward continuations of nested boxes collar every larger box]
\label{lem:emod-ext-collars}
Let $n\geq1$ and $a,b,p\geq0$, let $(\mathbf B,E)\in(\sNest_{a,b})_p$ with $B_b(q)=\prod_{i=1}^n[\ell_{i,b}^-(q),\ell_{i,b}^+(q)]$, and let $\operatorname{ext}(E)$ be its outward continuation (\lk{construction.17.1.32}{Construction\nobreakspace 17.1.32\null }).
Then $\operatorname{ext}(E)$ is a flagged-stratified family over $\DSt{a}\times\Delta^p$, and there exists $\delta_0>0$ with the following properties:
\begin{enumerate}[label=\textup{(\roman*)}]
  \item\ilb{item:emod-collared-chain-strict-outward-translation-invariance}
    for every $1\leq i\leq n$ and every $q\in\Delta^p$, $\operatorname{ext}(E)$ is invariant under translation in $x_i$ on $\{x_i>\ell_{i,b}^+(q)-\delta_0\}\times\DSt{a}\times\{q\}$ and on $\{x_i<\ell_{i,b}^-(q)+\delta_0\}\times\DSt{a}\times\{q\}$;
  \item\ilb{item:emod-collared-chain-strict-outward-fibrewise-collared}
    every box $B_r$ ($0\leq r\leq b$), and every moving box $B'\in(\operatorname{BoxCh}_0)_p$ satisfying $B_b(q)\subseteq B'(q)$ for all $q\in\Delta^p$, is fibrewise collared in $\operatorname{ext}(E)$ with width $\delta_0$ (\lk{definition.17.1.17}{Definition\nobreakspace 17.1.17\null }).
\end{enumerate}
\end{lemma}
\begin{proof}[prf:emod-ext-collars]
Choose $\phi\in(\Chart_b^{\mathrm{box}})_p$ lifting $\mathbf B$ with $F=\phi^*E\in(\sNest^{\mathrm{fix}}_{a,b})_p$, let $\delta\in(0,1)$ be a collar width of $F$ on $D_{b+1}$ (\lk{definition.17.1.5}{Definition\nobreakspace 17.1.5\null }), and set $\widehat\Phi(y,t,q)=(\operatorname{ext}_1(\phi)(y,q),t,q)$ (\lk{construction.17.1.18}{Construction\nobreakspace 17.1.18\null }).
By \lk{construction.17.1.32}{Construction\nobreakspace 17.1.32\null }, $\widehat\Phi^*\operatorname{ext}(E)=\operatorname{ext}(F)$.
By \lk{section*.2072}{Lemma\nobreakspace 17.1.14\null \nobreakspace\textup{{\textup  {(ii)}}\null }}, $\operatorname{ext}(F)\in\Past(\FlagR{n}\times\DSt{a}\times\Delta^p)$, and for every $1\leq i\leq n$, $\operatorname{ext}(F)$ is invariant under translation in $y_i$ on $\{y_i>b+1-\delta\}\times\DSt{a}\times\Delta^p$ and on $\{y_i<-(b+1)+\delta\}\times\DSt{a}\times\Delta^p$.
Pulling $\operatorname{ext}(F)$ back along $\widehat\Phi^{-1}$ shows that $\operatorname{ext}(E)$ is a flagged-stratified family over $\DSt{a}\times\Delta^p$ (\lk{lemma.17.1.19}{Lemma\nobreakspace 17.1.19\null }, \lk{section*.1383}{Lemma\nobreakspace 13.3.3\null \nobreakspace\textup{{\textup  {(iii)}}\null }}, \lk{proposition.13.5.3}{Proposition\nobreakspace 13.5.3\null }).

Each $\phi_i$ is jointly continuous on $[-(b+1),b+1]\times\Delta^p$ and strictly increasing in the first coordinate with $\phi_i(\pm(b+1),q)=\ell_{i,b}^\pm(q)$ (\lk{construction.17.1.15}{Construction\nobreakspace 17.1.15\null }).
By compactness of $\Delta^p$, there exists $\delta_1>0$ such that, for every $1\leq i\leq n$ and every $q\in\Delta^p$,
\[
  \phi_i(b+1-\delta,q)\leq\ell_{i,b}^+(q)-\delta_1,
  \qquad
  \phi_i(-(b+1)+\delta,q)\geq\ell_{i,b}^-(q)+\delta_1.
\]
Fix $1\leq i\leq n$ and $(t,q)\in\DSt{a}\times\Delta^p$, and let $\sigma$ be a segment in direction $x_i$ inside $\{x_i>\ell_{i,b}^+(q)-\delta_1\}\times\{(t,q)\}$.
By strict monotonicity of $\operatorname{ext}_1(\phi)_i(-,q)$ and the first displayed inequality, $\widehat\Phi^{-1}(\sigma)$ is a segment in direction $y_i$ inside $\{y_i>b+1-\delta\}\times\{(t,q)\}$, so it lies in one stratum of $\operatorname{ext}(F)$.
Hence $\sigma$ lies in one stratum of $\operatorname{ext}(E)$.
By the second displayed inequality, the same argument applies to every segment in direction $x_i$ inside $\{x_i<\ell_{i,b}^-(q)+\delta_1\}\times\{(t,q)\}$.
This proves~\lk{section*.2092}{\textup{{\textup  {(i)}}\null }} for every $0<\delta_0\leq\delta_1$.

Let $B'\in(\operatorname{BoxCh}_0)_p$ satisfy $B_b(q)\subseteq B'(q)=\prod_{i=1}^n[\ell_i'^-(q),\ell_i'^+(q)]$ for every $q\in\Delta^p$.
For every $q\in\Delta^p$, $(J,\epsilon)\in\cF_n$, $j\in J$, and $x\in W_{J,\delta_1}^\epsilon(B'(q))$, we have $x_j>\ell_j'^+(q)-\delta_1\geq\ell_{j,b}^+(q)-\delta_1$ when $\epsilon_j=+$ and $x_j<\ell_j'^-(q)+\delta_1\leq\ell_{j,b}^-(q)+\delta_1$ when $\epsilon_j=-$.
Hence $B'$, and in particular $B_b$, is fibrewise collared in $\operatorname{ext}(E)$ with width $\delta_1$ by~\lk{section*.2092}{\textup{{\textup  {(i)}}\null }}.
By \lk{section*.2088}{Lemma\nobreakspace 17.1.29\null \nobreakspace\textup{{\textup  {(i)}}\null }}, when $b\geq1$ there is $\eta_1>0$ such that, for every $0\leq r<b$ and every $q\in\Delta^p$, $B_r(q)^{+\eta_1}\subseteq\operatorname{int}(B_b(q))$ and $B_r$ is fibrewise collared in $E$ with width $\eta_1$.
For every $0\leq r<b$, every $q\in\Delta^p$, and every $(J,\epsilon)\in\cF_n$, the families $\operatorname{ext}(E)$ and $E$ agree on $\operatorname{int}(B_b(q))\times\DSt{a}\times\{q\}$, which contains $W_{J,\eta_1}^\epsilon(B_r(q))\times\DSt{a}\times\{q\}$; hence $B_r$ is fibrewise collared in $\operatorname{ext}(E)$ with width $\eta_1$ (\lk{section*.2058}{Lemma\nobreakspace 17.1.7\null \nobreakspace\textup{{\textup  {(ii)}}\null }}).
Taking $\delta_0=\delta_1$ for $b=0$ and $\delta_0=\min\{\delta_1,\eta_1\}$ for $b\geq1$ yields~\lk{section*.2092}{\textup{{\textup  {(i)}}\null }} and~\lk{section*.2093}{\textup{{\textup  {(ii)}}\null }} (\lk{lemma.17.1.9}{Lemma\nobreakspace 17.1.9\null }).
\end{proof}

\begin{corollary}[Enlarging the chain of a nested box]
\label{cor:emod-ext-enlarged-chains}
Let $n\geq1$, $a,b,b',p\geq0$, and $(\mathbf B,E)\in(\sNest_{a,b})_p$.
Let $\mathbf B'=(B'_0\boxin\cdots\boxin B'_{b'})\in(\operatorname{BoxCh}_{b'})_p$ be such that, for every $0\leq r\leq b'$, either $B'_r\in\{B_0,\ldots,B_b\}$ or $B_b(q)\subseteq B'_r(q)$ for every $q\in\Delta^p$.
Then
\[
  \bigl(\mathbf B',\,\operatorname{ext}(E)\|_{B'_{b'}}\bigr)\in(\sNest_{a,b'})_p.
\]
\end{corollary}
\begin{proof}[prf:emod-ext-enlarged-chains]
By \lk{lemma.17.1.33}{Lemma\nobreakspace 17.1.33\null }, $\operatorname{ext}(E)$ is flagged-stratified and every $B'_r$ ($0\leq r\leq b'$) is fibrewise collared in $\operatorname{ext}(E)$ with a common width $\delta_0>0$.
Hence $(\mathbf B',\operatorname{ext}(E)\|_{B'_{b'}})\in(\sNest_{a,b'})_p$ by \lk{section*.2089}{Lemma\nobreakspace 17.1.29\null \nobreakspace\textup{{\textup  {(ii)}}\null }}.
\end{proof}

\begin{lemma}[Face-refined restriction along nested boxes]
\label{lem:emod-face-refined-restriction}
Let $n\geq1$, $a,b,p\geq0$, and $(\mathbf B,E)\in(\sNest_{a,b})_p$ (\lk{definition.17.1.21}{Definition\nobreakspace 17.1.21\null }), and let $B'\in(\operatorname{BoxCh}_0)_p$ satisfy either $B'=B_b$ or $B'(q)\boxin B_b(q)$ for every $q\in\Delta^p$.
We use \lk{notation.17.1.16}{Notation\nobreakspace 17.1.16\null } and \lk{construction.17.1.32}{Construction\nobreakspace 17.1.32\null }.
\begin{enumerate}[label=\textup{(\roman*)}]
  \item\ilb{item:emod-face-refined-restriction-nested}
    One has $E\|_{B'}=\operatorname{ext}(E)\|_{B'}$.
  \item\ilb{item:emod-face-refined-restriction-interior-open}
    Every member $K$ of $E\|_{B'}$ contained in $\operatorname{int}\angles{B'}$ is a nonempty open subset of a member $S$ of $E$ contained in $\operatorname{int}\angles{B_b}$, which is in turn a nonempty open subset of a stratum $T$ of $\operatorname{ext}(E)$, with $\dim K=\dim S=\dim T$.
\end{enumerate}
\end{lemma}
\begin{proof}[prf:emod-face-refined-restriction]
\emph{Assertion~\lk{section*.2096}{\textup{{\textup  {(i)}}\null }}.}
By \lk{construction.17.1.32}{Construction\nobreakspace 17.1.32\null }, $\operatorname{ext}(E)\|_{B_b}=E$, which is the claim for $B'=B_b$.
Otherwise $B'(q)\boxin B_b(q)$ for every $q\in\Delta^p$, and every open face of $B'$ lies in $\operatorname{int}\angles{B_b}$, where $\operatorname{ext}(E)$ restricts to $E|_{\operatorname{int}\angles{B_b}}$.
Restricting both families further to the open faces of $B'$ yields $E\|_{B'}=\operatorname{ext}(E)\|_{B'}$ (\lk{section*.1381}{Lemma\nobreakspace 13.3.3\null \nobreakspace\textup{{\textup  {(i)}}\null }}).

\emph{Assertion~\lk{section*.2097}{\textup{{\textup  {(ii)}}\null }}.}
We have $\operatorname{int}\angles{B'}\subseteq\operatorname{int}\angles{B_b}$.
Let $K$ be a member of $E\|_{B'}$ contained in $\operatorname{int}\angles{B'}$.
Then $K$ is a connected component of $S\cap\operatorname{int}\angles{B'}$ for a member $S$ of $E$ meeting $\operatorname{int}\angles{B_b}$.
Because $E$ refines the open faces of $B_b$, we have $S\subseteq\operatorname{int}\angles{B_b}$.
Moreover, $S$ is a connected component of $T\cap\operatorname{int}\angles{B_b}$ for a stratum $T$ of the flagged-stratified family $\operatorname{ext}(E)$ (\lk{lemma.17.1.33}{Lemma\nobreakspace 17.1.33\null }).
By \lk{section*.1296}{Proposition\nobreakspace 11.2.31\null \nobreakspace\textup{{\textup  {(i)}}\null }}, $T$ is a PL manifold of pure dimension, hence locally connected.
Thus $S$ is a nonempty open subset of $T$ and $K$ is a nonempty open subset of $S$, so $\dim K=\dim S=\dim T$.
\end{proof}

\begin{definition}[Clamp-invariance beyond a moving box]
\label{def:emod-clamp-invariant}
Let $n\geq1$ and $a,p\geq0$, and let $B\in(\operatorname{BoxCh}_0)_p$ be a moving box (\lk{construction.17.1.15}{Construction\nobreakspace 17.1.15\null }, \lk{notation.17.1.16}{Notation\nobreakspace 17.1.16\null }).
A partition $V$ of $\R^n\times\DSt{a}\times\Delta^p$ into connected subsets is \emph{clamp-invariant beyond $B$} if for every point $y\in\R^n\times\DSt{a}\times\Delta^p$, the points $y$ and $\clamp_{\angles{B}}(y)$ lie in one member of $V$.
\end{definition}

\begin{lemma}[Translation-invariant ends give clamp-invariance]
\label{lem:emod-clamp-chaining}
Let $n\geq1$ and $a,p\geq0$, let $B\in(\operatorname{BoxCh}_0)_p$ be a moving box with $B(q)=\prod_{i=1}^n[\ell_i^-(q),\ell_i^+(q)]$, let $V$ be a partition of $\R^n\times\DSt{a}\times\Delta^p$ into connected subsets, and let $\delta>0$ (\lk{notation.17.1.2}{Notation\nobreakspace 17.1.2\null }, \lk{definition.17.1.36}{Definition\nobreakspace 17.1.36\null }).
\begin{enumerate}[label=\textup{(\roman*)}]
  \item\ilb{item:emod-clamp-chaining-ends}
    If, for every $1\leq i\leq n$ and every $q\in\Delta^p$, $V$ is invariant under translation in $x_i$ on $\{x_i>\ell_i^+(q)-\delta\}\times\DSt{a}\times\{q\}$ and on $\{x_i<\ell_i^-(q)+\delta\}\times\DSt{a}\times\{q\}$, then $V$ is clamp-invariant beyond $B$.
  \item\ilb{item:emod-clamp-chaining-deflated}
    If $V$ is clamp-invariant beyond $B$, $B$ is fibrewise collared in $V$ with width $\delta$ (\lk{definition.17.1.17}{Definition\nobreakspace 17.1.17\null }), and $4\delta<\ell_i^+(q)-\ell_i^-(q)$ for every $1\leq i\leq n$ and every $q\in\Delta^p$, then $V$ is clamp-invariant beyond $B^{-\delta/2}$.
\end{enumerate}
\end{lemma}
\begin{proof}[prf:emod-clamp-chaining]
Let $y=(x,t,q)\in\R^n\times\DSt{a}\times\Delta^p$.

\emph{Assertion~\lk{section*.2099}{\textup{{\textup  {(i)}}\null }}.}
Clamp the coordinates $x_i\notin[\ell_i^-(q),\ell_i^+(q)]$ onto $[\ell_i^-(q),\ell_i^+(q)]$ one at a time.
When $x_i>\ell_i^+(q)$, the segment in direction $x_i$ from $x_i$ to $\ell_i^+(q)$ lies in $\{x_i>\ell_i^+(q)-\delta\}\times\{(t,q)\}$, so it lies in one member of $V$ by translation invariance on this end.
When $x_i<\ell_i^-(q)$, the segment from $x_i$ to $\ell_i^-(q)$ lies in $\{x_i<\ell_i^-(q)+\delta\}\times\{(t,q)\}$, so it likewise lies in one member of $V$.
Chaining these segments joins $y$ to $\clamp_{\angles{B}}(y)$ inside one member of $V$.

\emph{Assertion~\lk{section*.2100}{\textup{{\textup  {(ii)}}\null }}.}
Put $B''=B^{-\delta/2}$.
By clamp-invariance beyond $B$, $y$ and $(z^0,t,q)$ lie in one member of $V$, where $z^0=\clamp_{B(q)}(x)$.
For $i=1,\ldots,n$ in turn, let $z^i$ be obtained from $z^{i-1}$ by clamping its $i$th coordinate onto $[\ell_i^-(q)+\tfrac\delta2,\ell_i^+(q)-\tfrac\delta2]$.
Since clamping onto an interval followed by clamping onto a subinterval equals clamping onto the subinterval, $z^n=\clamp_{B''(q)}(z^0)=\clamp_{B''(q)}(x)$.
Fix $1\leq i\leq n$ with $z^i\neq z^{i-1}$, and suppose first that $z^{i-1}_i\in(\ell_i^+(q)-\tfrac\delta2,\ell_i^+(q)]$.
Let $J$ be the set of indices $j\in\{1,\ldots,n\}$ such that $z^{i-1}_j$ lies at distance less than $\delta$ from $\ell_j^-(q)$ or $\ell_j^+(q)$, and let $\epsilon_j\in\{-,+\}$ be the sign of that endpoint, which is unique because $4\delta<\ell_j^+(q)-\ell_j^-(q)$.
Then $i\in J$ and $\epsilon_i=+$.
Along the segment from $z^{i-1}$ to $z^i$, the coordinate $x_i$ stays in $[\ell_i^+(q)-\tfrac\delta2,\ell_i^+(q)]$, while every other coordinate is constant.
For every $m\notin J$, $z^{i-1}_m$ lies in $[\ell_m^-(q),\ell_m^+(q)]$ at distance at least $\delta$ from both endpoints, hence in $(\ell_m^-(q),\ell_m^+(q))$.
Thus the segment from $(z^{i-1},t,q)$ to $(z^i,t,q)$ lies in $W_{J,\delta}^\epsilon(B(q))\times\{(t,q)\}$ in direction $x_i$ with $i\in J$, so it lies in one member of $V$ (\lk{section*.2057}{Lemma\nobreakspace 17.1.7\null \nobreakspace\textup{{\textup  {(i)}}\null }}).
In the remaining case $z^{i-1}_i\in[\ell_i^-(q),\ell_i^-(q)+\tfrac\delta2)$, the same index set $J$ has $i\in J$ and $\epsilon_i=-$, and the segment again lies in $W_{J,\delta}^\epsilon(B(q))\times\{(t,q)\}$, hence in one member of $V$.
Chaining over $i=1,\ldots,n$ shows that $y$ and $\clamp_{\angles{B''}}(y)=(z^n,t,q)$ lie in one member of $V$.
\end{proof}

\begin{lemma}[Clamp-invariant families are determined inside their box]
\label{lem:emod-clamp-determination}
Let $n\geq1$ and $a,p\geq0$, and let $B\in(\operatorname{BoxCh}_0)_p$ be a moving box (\lk{definition.17.1.36}{Definition\nobreakspace 17.1.36\null }).
Let $V$ and $V'$ be partitions of $\R^n\times\DSt{a}\times\Delta^p$ into connected subsets that are clamp-invariant beyond $B$, and suppose that, for some $\eta>0$, $B$ is fibrewise collared with width $\eta$ in both $V$ and $V'$ (\lk{definition.17.1.17}{Definition\nobreakspace 17.1.17\null }).
If $V|_{\operatorname{int}\angles{B}}=V'|_{\operatorname{int}\angles{B}}$ (\lk{definition.13.2.9}{Definition\nobreakspace 13.2.9\null }), then $V=V'$.
In particular, $V=V'$ whenever $V\|_B=V'\|_B$ (\lk{notation.17.1.16}{Notation\nobreakspace 17.1.16\null }).
\end{lemma}
\begin{proof}[prf:emod-clamp-determination]
Write $B(q)=\prod_{i=1}^n[\ell_i^-(q),\ell_i^+(q)]$.
By compactness of $\Delta^p$ and continuity of the endpoint functions, choose $\delta\in(0,\eta]$ such that $4\delta<\ell_i^+(q)-\ell_i^-(q)$ for every $1\leq i\leq n$ and every $q\in\Delta^p$.
Then $B$ is fibrewise collared with width $\delta$ in both $V$ and $V'$ (\lk{lemma.17.1.9}{Lemma\nobreakspace 17.1.9\null }).
Put $B''=B^{-\delta/2}$ and $c=\clamp_{\angles{B''}}$ (\lk{notation.17.1.2}{Notation\nobreakspace 17.1.2\null }, \lk{notation.17.1.16}{Notation\nobreakspace 17.1.16\null }); the map $c$ is continuous.
Fix $U\in\{V,V'\}$.

\emph{Step~1: $U$ is clamp-invariant beyond $B''$.}
This is \lk{section*.2100}{Lemma\nobreakspace 17.1.37\null \nobreakspace\textup{{\textup  {(ii)}}\null }} applied to $U$.

\emph{Step~2: for every member $S\in U$, the intersection $S\cap\operatorname{int}\angles{B}$ is connected.}
By Step~1, $c(S)\subseteq S$, and since $B''(q)\subseteq\operatorname{int}(B(q))$ for every $q\in\Delta^p$, we have $c(S)\subseteq S\cap\operatorname{int}\angles{B}$.
Because $S$ is connected and $c$ is continuous, $c(S)$ is connected.
Let $y=(x,t,q)\in S\cap\operatorname{int}\angles{B}$.
Every point $z$ on the segment from $y$ to $c(y)$ in $\R^n\times\{(t,q)\}$ satisfies $c(z)=c(y)$, so $z\in S$ by Step~1, and $z\in\operatorname{int}\angles{B}$ by convexity of $\operatorname{int}(B(q))$.
Hence $S\cap\operatorname{int}\angles{B}$ is a union of connected sets each meeting the connected set $c(S)$, so it is connected.

\emph{Step~3: $V=V'$.}
Refining by the faces of $B$ leaves $\operatorname{int}\angles{B}$ uncut, so the members of $U\|_B$ lying in $\operatorname{int}\angles{B}$ form $U|_{\operatorname{int}\angles{B}}$; hence $V\|_B=V'\|_B$ implies $V|_{\operatorname{int}\angles{B}}=V'|_{\operatorname{int}\angles{B}}$.
By Step~2, the members of $U|_{\operatorname{int}\angles{B}}$ are the sets $S\cap\operatorname{int}\angles{B}$ ($S\in U$) themselves, so $V$ and $V'$ have the same sets $S\cap\operatorname{int}\angles{B}$.
Let $y,z\in\R^n\times\DSt{a}\times\Delta^p$.
By Step~1, $y$ and $z$ lie in one member $S$ of $U$ if and only if $c(y)$ and $c(z)$ lie in $S\cap\operatorname{int}\angles{B}$.
Therefore $y$ and $z$ lie in one member of $V$ if and only if they lie in one member of $V'$, so $V=V'$.
\end{proof}

\begin{lemma}[Outward continuation does not depend on the enclosing box]
\label{lem:emod-continuation-transitive}
Let $n\geq1$, $a,p\geq0$, and $(B,E)\in(\sNest_{a,0})_p$ (\lk{definition.17.1.21}{Definition\nobreakspace 17.1.21\null }, \lk{construction.17.1.32}{Construction\nobreakspace 17.1.32\null }).
Let $B'\in(\operatorname{BoxCh}_0)_p$ satisfy $B(q)\subseteq B'(q)$ for every $q\in\Delta^p$, and put $E'=\operatorname{ext}(E)\|_{B'}$ (\lk{notation.17.1.16}{Notation\nobreakspace 17.1.16\null }).
\begin{enumerate}[label=\textup{(\roman*)}]
  \item\ilb{item:emod-continuation-transitive-clamp}
    The partition $\operatorname{ext}(E)$ is clamp-invariant beyond $B$ and beyond $B'$ (\lk{definition.17.1.36}{Definition\nobreakspace 17.1.36\null }).
  \item\ilb{item:emod-continuation-transitive-ext}
    One has $(B',E')\in(\sNest_{a,0})_p$ and $\operatorname{ext}(E')=\operatorname{ext}(E)$.
\end{enumerate}
\end{lemma}
\begin{proof}[prf:emod-continuation-transitive]
\emph{Assertion~\lk{section*.2103}{\textup{{\textup  {(i)}}\null }}.}
By \lk{section*.2092}{Lemma\nobreakspace 17.1.33\null \nobreakspace\textup{{\textup  {(i)}}\null }} and \lk{section*.2099}{Lemma\nobreakspace 17.1.37\null \nobreakspace\textup{{\textup  {(i)}}\null }}, $\operatorname{ext}(E)$ is clamp-invariant beyond $B$.
Because $B(q)\subseteq B'(q)$ for every $q\in\Delta^p$, coordinatewise clamping satisfies $\clamp_{B(q)}\circ\clamp_{B'(q)}=\clamp_{B(q)}$, so $\clamp_{\angles{B}}(\clamp_{\angles{B'}}(y))=\clamp_{\angles{B}}(y)$ for every $y\in\R^n\times\DSt{a}\times\Delta^p$.
Hence $y$ and $\clamp_{\angles{B'}}(y)$ lie in the member of $\operatorname{ext}(E)$ containing $\clamp_{\angles{B}}(y)$, so $\operatorname{ext}(E)$ is clamp-invariant beyond $B'$.

\emph{Assertion~\lk{section*.2104}{\textup{{\textup  {(ii)}}\null }}.}
Applying \lk{corollary.17.1.34}{Corollary\nobreakspace 17.1.34\null } with $b=b'=0$ and $B'_0=B'$ places $(B',E')$ in $(\sNest_{a,0})_p$.
Put $V=\operatorname{ext}(E')$ and $V'=\operatorname{ext}(E)$.
By \lk{lemma.17.1.33}{Lemma\nobreakspace 17.1.33\null } for $(B',E')$ and for $(B,E)$, both $V$ and $V'$ are flagged-stratified families over $\DSt{a}\times\Delta^p$, hence partitions into connected subsets (\lk{definition.13.2.25}{Definition\nobreakspace 13.2.25\null }, \lk{definition.11.2.5}{Definition\nobreakspace 11.2.5\null }), and $B'$ is fibrewise collared in both $V$ and $V'$ (\lk{section*.2093}{Lemma\nobreakspace 17.1.33\null \nobreakspace\textup{{\textup  {(ii)}}\null }}).
By Assertion~\lk{section*.2103}{\textup{{\textup  {(i)}}\null }} applied to $(B',E')$ and to $(B,E)$, both $V$ and $V'$ are clamp-invariant beyond $B'$.
We have $V'\|_{B'}=E'$ by definition, and $V\|_{B'}=\operatorname{ext}(E')\|_{B'}=E'$ by \lk{construction.17.1.32}{Construction\nobreakspace 17.1.32\null }.
Therefore \lk{lemma.17.1.38}{Lemma\nobreakspace 17.1.38\null } gives $V=V'$.
\end{proof}

\begin{lemma}[Outward continuation commutes with base change]
\label{lem:emod-ext-base-change}
Let $n\geq1$, $a,b,p\geq0$, and $(\mathbf B,E)\in(\sNest_{a,b})_p$.
Let $\alpha\colon[a']\to[a]$ and $\sigma\colon[p']\to[p]$ be maps in $\Delta$, put $g=\abs{\alpha}\times\abs{\sigma}\colon\DSt{a'}\times\Delta^{p'}\to\DSt{a}\times\Delta^p$, and write $(g^*\mathbf B,g^*E)$ for the image of $(\mathbf B,E)$ under the corresponding operators of $\sNest$ (\lk{lemma.17.1.30}{Lemma\nobreakspace 17.1.30\null }).
Then $\operatorname{ext}(g^*E)=g^*\operatorname{ext}(E)$ (\lk{construction.17.1.32}{Construction\nobreakspace 17.1.32\null }).
\end{lemma}
\begin{proof}[prf:emod-ext-base-change]
Set $B'=g^*B_b$, $V=g^*\operatorname{ext}(E)$, and $V'=\operatorname{ext}(g^*E)$.
By \lk{section*.2092}{Lemma\nobreakspace 17.1.33\null \nobreakspace\textup{{\textup  {(i)}}\null }} and \lk{section*.2099}{Lemma\nobreakspace 17.1.37\null \nobreakspace\textup{{\textup  {(i)}}\null }}, $\operatorname{ext}(E)$ is clamp-invariant beyond $B_b$.

For each $0\leq m\leq a'$, let $g_m$ be the restriction of $g$ to the $m$th row $\Row_m^{a'}\times\Delta^{p'}$ and put
\[
  \operatorname{int}\angles{B'}_m=\operatorname{int}\angles{B'}\cap\bigl(\R^n\times\Row_m^{a'}\times\Delta^{p'}\bigr).
\]
Because $(g^*\mathbf B,g^*E)$ lies in $(\sNest_{a',b})_{p'}$, the family $V'$ is flagged-stratified, $B'$ is fibrewise collared in $V'$, and $V'$ is clamp-invariant beyond $B'$ (\lk{lemma.17.1.33}{Lemma\nobreakspace 17.1.33\null }, \lk{section*.2099}{Lemma\nobreakspace 17.1.37\null \nobreakspace\textup{{\textup  {(i)}}\null }}).
The members of $V$ are connected by \lk{definition.13.2.9}{Definition\nobreakspace 13.2.9\null }.

\emph{Step~1: $V$ is clamp-invariant beyond $B'$.}
Let $0\leq m\leq a'$ and let $y'=(x,t',q')$ lie over the $m$th row of $\DSt{a'}\times\Delta^{p'}$.
Every point on the segment from $y'$ to $\clamp_{\angles{B'}}(y')$ in $\R^n\times\{(t',q')\}$ maps under $\id_{\R^n}\times g_m$ to a point $z$ with $\clamp_{\angles{B_b}}(z)=\clamp_{\angles{B_b}}((\id_{\R^n}\times g_m)(y'))$.
Since $\operatorname{ext}(E)$ is clamp-invariant beyond $B_b$, the image of the segment lies in one member $S$ of $\operatorname{ext}(E)$.
Hence the segment is a connected subset of $(\id_{\R^n}\times g_m)^{-1}(S)$ and lies in one member of $V$.

\emph{Step~2: $B'$ is fibrewise collared in $V$.}
Let $\delta_0>0$ be as in \lk{lemma.17.1.33}{Lemma\nobreakspace 17.1.33\null } for $(\mathbf B,E)$.
For every $0\leq m\leq a'$, every $(J,\epsilon)\in\cF_n$, every $j\in J$, and every $(t',q')\in\Row_m^{a'}\times\Delta^{p'}$, every segment in direction $x_j$ inside $W_{J,\delta_0}^\epsilon(B'(q'))\times\{(t',q')\}$ maps under $\id_{\R^n}\times g_m$ to a segment in direction $x_j$ inside $W_{J,\delta_0}^\epsilon(B_b(\abs{\sigma}(q')))\times\{g_m(t',q')\}$, which lies in one member $S$ of $\operatorname{ext}(E)$ (\lk{section*.2093}{Lemma\nobreakspace 17.1.33\null \nobreakspace\textup{{\textup  {(ii)}}\null }}, \lk{section*.2057}{Lemma\nobreakspace 17.1.7\null \nobreakspace\textup{{\textup  {(i)}}\null }}).
Hence the original segment is a connected subset of $(\id_{\R^n}\times g_m)^{-1}(S)$ and lies in one member of $V$, so $B'$ is fibrewise collared in $V$ with width $\delta_0$ (\lk{section*.2057}{Lemma\nobreakspace 17.1.7\null \nobreakspace\textup{{\textup  {(i)}}\null }}).

\emph{Step~3: $V|_{\operatorname{int}\angles{B'}}=V'|_{\operatorname{int}\angles{B'}}$, so $V=V'$.}
For every $0\leq m\leq a'$, the fibrewise open box $\operatorname{int}\angles{B'}_m$ is the preimage of $\operatorname{int}\angles{B_b}$ under $\id_{\R^n}\times g_m$.
By \lk{section*.1381}{Lemma\nobreakspace 13.3.3\null \nobreakspace\textup{{\textup  {(i)}}\null }} applied to the inclusions and $\id_{\R^n}\times g_m$, the partition $V|_{\operatorname{int}\angles{B'}_m}$ consists of the connected components of the sets $(\id_{\R^n}\times g_m)^{-1}(S\cap\operatorname{int}\angles{B_b})$ for $S\in\operatorname{ext}(E)$.
On the other hand, $V'\|_{B'}=g^*E$ (\lk{construction.17.1.32}{Construction\nobreakspace 17.1.32\null }), whose restriction to $\operatorname{int}\angles{B'}_m$ consists of the connected components of $(\id_{\R^n}\times g_m)^{-1}(K)$ for the members $K$ of $E|_{\operatorname{int}\angles{B_b}}$.
Since $E|_{\operatorname{int}\angles{B_b}}=\operatorname{ext}(E)|_{\operatorname{int}\angles{B_b}}$ (\lk{construction.17.1.32}{Construction\nobreakspace 17.1.32\null }), \lk{section*.1381}{Lemma\nobreakspace 13.3.3\null \nobreakspace\textup{{\textup  {(i)}}\null }} gives $V|_{\operatorname{int}\angles{B'}}=V'|_{\operatorname{int}\angles{B'}}$.
Applying \lk{lemma.17.1.38}{Lemma\nobreakspace 17.1.38\null } therefore yields $V=V'$.
\end{proof}

\begin{lemma}[Restricting the outward continuation commutes with base change]
\label{lem:emod-ext-restriction-base-change}
Let $n\geq1$, $a,b,p\geq0$, and $(\mathbf B,E)\in(\sNest_{a,b})_p$, and let $B'\in(\operatorname{BoxCh}_0)_p$ satisfy $B_b(q)\subseteq B'(q)$ for every $q\in\Delta^p$.
For all $\alpha\colon[a']\to[a]$ and $\sigma\colon[p']\to[p]$ in $\Delta$, putting $g=\abs{\alpha}\times\abs{\sigma}$, one has
\[
  g^*\bigl(\operatorname{ext}(E)\|_{B'}\bigr)=\operatorname{ext}(g^*E)\|_{g^*B'}.
\]
\end{lemma}
\begin{proof}[prf:emod-ext-restriction-base-change]
For each $0\leq m\leq a'$, write $g_m$ for the restriction of $g$ to $\Row_m^{a'}\times\Delta^{p'}$.
Every fibrewise open cell of $g^*B'$ over row~$m$ is the preimage of the corresponding fibrewise open cell of $B'$ under $\id_{\R^n}\times g_m$.
Hence \lk{section*.1381}{Lemma\nobreakspace 13.3.3\null \nobreakspace\textup{{\textup  {(i)}}\null }} and \lk{lemma.17.1.40}{Lemma\nobreakspace 17.1.40\null } yield
\[
  g^*\bigl(\operatorname{ext}(E)\|_{B'}\bigr)
  =\bigl(g^*\operatorname{ext}(E)\bigr)\|_{g^*B'}
  =\operatorname{ext}(g^*E)\|_{g^*B'}.\qedhere
\]
\end{proof}

\begin{lemma}[Outward continuation is homotopic to the interior isomorphism]
\label{lem:emod-ext-base-change-homotopy}
Let $n\geq1$.
Outward continuation $(B_0,E)\mapsto\operatorname{ext}(E)$ (\lk{construction.17.1.32}{Construction\nobreakspace 17.1.32\null }) defines a morphism
\[
  \mathrm{ext}_0\colon\sNest_{\bullet,0}\longrightarrow\Past\bigl(\FlagR{n}\times\DSt{\bullet}\times\Delta^\bullet\bigr)
\]
in $\Fun(\Delta^{\op},\sSet)$.
Its restriction along the fixed-cube inclusion $j\colon\sNest^{\mathrm{fix}}_{\bullet,0}=\Norm_{n,\bullet}\to\sNest_{\bullet,0}$ is simplicially homotopic, strictly naturally in $[a]\in\Delta^{\op}$, to the interior isomorphism $\operatorname{int}\colon\Norm_{n,\bullet}\xrightarrow{\cong}\Past(\FlagR{n}\times\DSt{\bullet}\times\Delta^\bullet)$ of \lk{corollary.13.9.4}{Corollary\nobreakspace 13.9.4\null }.
In particular, $\mathrm{ext}_0$ is an objectwise weak equivalence in $\Fun(\Delta^{\op},\sSet)$.
\end{lemma}
\begin{proof}[prf:emod-ext-base-change-homotopy]
Let $(B_0,E)\in(\sNest_{a,0})_p$.
By \lk{lemma.17.1.33}{Lemma\nobreakspace 17.1.33\null }, $\operatorname{ext}(E)$ is a flagged-stratified family over $\DSt{a}\times\Delta^p$.
Let $R>0$ be the maximum of $\abs{\ell_{i,0}^\epsilon(q)}$ over $1\leq i\leq n$, $\epsilon\in\{-,+\}$, and $q\in\Delta^p$.
By \lk{section*.2092}{Lemma\nobreakspace 17.1.33\null \nobreakspace\textup{{\textup  {(i)}}\null }}, $R$ is an end radius of $\operatorname{ext}(E)$, so $\operatorname{ext}(E)\in\Past(\FlagR{n}\times\DSt{a}\times\Delta^p)$.
Strict naturality of $\mathrm{ext}_0$ in both $[a]$ and $[p]$ holds by \lk{lemma.17.1.40}{Lemma\nobreakspace 17.1.40\null }.

Let $a\geq0$, let $P$ be a parameter polytope, and let $F\in\Norm_{n,a}(P)$ have collar width $\delta\in(0,1)$.
By \lk{section*.2072}{Lemma\nobreakspace 17.1.14\null \nobreakspace\textup{{\textup  {(ii)}}\null }}, $\operatorname{ext}(F)$ is invariant under translation in $x_i$ on $\{x_i>1-\delta\}$ and on $\{x_i<-(1-\delta)\}$ for every $1\leq i\leq n$.
Clamping the coordinates onto $[-1,1]$ one at a time therefore keeps every point in its stratum of $\operatorname{ext}(F)$.
So the pullback of $\operatorname{ext}(F)$ along a map does not change when the spatial coordinates of the map are clamped onto $[-1,1]$.
In particular, the inverse of the interior bijection $\operatorname{int}$ (\lk{theorem.13.8.11}{Theorem\nobreakspace 13.8.11\null }) sends $\operatorname{ext}(F)$ to the normal family whose restriction to $\mathring D^n$ pulls $\operatorname{ext}(F)$ back coordinatewise along $\clamp_{[-1,1]}(\varrho^{-1}(y))=\clamp_{[-1,1]}(2y)$ (\lk{notation.13.6.7}{Notation\nobreakspace 13.6.7\null }).
Define the odd jointly PL homotopy
\[
  \tilde h_s(y)=\operatorname{sgn}(y)\min\bigl\{2\abs{y},\,\abs{y}+\tfrac12 s\bigr\}
  \qquad\bigl(y\in(-1,1),\ s\in[0,1]\bigr).
\]
For every $s\in[0,1]$, $\tilde h_s$ is strictly increasing from $(-1,1)$ onto $(-(1+\tfrac12 s),1+\tfrac12 s)$ with jointly PL inverse
\[
  \tilde h_s^{-1}(z)=\operatorname{sgn}(z)\max\bigl\{\tfrac12\abs{z},\,\abs{z}-\tfrac12 s\bigr\}
\]
on the open set $\{\abs{z}<1+\tfrac12 s\}$.
Pulling $\operatorname{ext}(F)$ back along $\tilde h_s^n$ coincides with pulling it back along the clamped map $h_s^n=(\clamp_{[-1,1]}\circ\tilde h_s)^n$.
Here $h_0=\id_{(-1,1)}$, $h_1(y)=\clamp_{[-1,1]}(2y)$, and $\abs{\tilde h_s(y)}>1-\delta$ whenever $\abs{y}>1-\delta/2$.

Put $\Phi(x,t,q,s)=((\tilde h_s^n\circ\varrho^n)(x),t,q,s)$.
By \lk{lemma.13.2.7}{Lemma\nobreakspace 13.2.7\null }, $\Phi$ is a coordinatewise PL flag isomorphism onto the open subset $\{(z,t,q,s):\norm{z}_\infty<1+\tfrac12 s\}$.
Base change along the projection $P\times[0,1]\to P$ gives the compact pasting family $G=\operatorname{ext}(F)\times[0,1]$ (\lk{section*.1551}{Theorem\nobreakspace 13.9.1\null \nobreakspace\textup{{\textup  {(ii)}}\null }}).
Its restriction to the image of $\Phi$ is flagged-stratified (\lk{lemma.13.4.45}{Lemma\nobreakspace 13.4.45\null }), and hence so is $\Phi^*G$ (\lk{proposition.13.5.3}{Proposition\nobreakspace 13.5.3\null }).
For $\epsilon\in\{-,+\}$, $\Phi$ maps every segment in direction $x_i$ inside $\{\epsilon x_i>\varrho^{-1}(1-\delta/2)\}$ onto a segment in direction $z_i$ inside $\{\epsilon z_i>1-\delta\}$, which lies in one stratum of $G$.
Hence $\Phi^*G$ lies in $\Past(\FlagR{n}\times\DSt{a}\times(P\times[0,1]))$ with end radius $\varrho^{-1}(1-\delta/2)$.
Applying closed-cube extension (\lk{theorem.13.8.11}{Theorem\nobreakspace 13.8.11\null }) produces a family in $\Norm_{n,a}(P\times[0,1])$ joining $F$ at $s=0$ to $\operatorname{int}^{-1}(\operatorname{ext}(F))$ at $s=1$.
Because $\tilde h_s$ acts only on spatial coordinates and does not depend on $\delta$, pulling back along the affine simplex graphs of $\Delta^1$ (\lk{section*.1553}{Theorem\nobreakspace 13.9.1\null \nobreakspace\textup{{\textup  {(iv)}}\null }}) defines a simplicial homotopy $\Norm_{n,a}\times\Delta^1\to\Norm_{n,a}$ from $\id$ to $\operatorname{int}^{-1}\circ(\mathrm{ext}_0\circ j)$, strictly natural in $[a]\in\Delta^{\op}$.
Composing with $\operatorname{int}$ yields a simplicial homotopy from $\operatorname{int}$ to $\mathrm{ext}_0\circ j$, strictly natural in $[a]\in\Delta^{\op}$.
Since $j\colon\sNest^{\mathrm{fix}}_{a,0}\to\sNest_{a,0}$ is a weak equivalence (\lk{proposition.17.1.27}{Proposition\nobreakspace 17.1.27\null }) and $\operatorname{int}$ is an isomorphism, two-out-of-three shows that $\mathrm{ext}_0$ is an objectwise weak equivalence.
\end{proof}

\begin{corollary}[Nested boxes in nesting degree zero]
\label{cor:emod-nest-degree-zero}
Let $n\geq0$.
The zigzag
\[
  \NestR{n}[\bullet,0]=\abs{\sNest_{\bullet,0}}
  \xleftarrow[\;\simeq\;]{\;\abs{j}\;}
  \abs{\sNest^{\mathrm{fix}}_{\bullet,0}}
  =\abs{\Norm_{n,\bullet}}
  \xrightarrow[\;\cong\;]{\;\abs{\operatorname{int}}\;}
  \PastR{n}_\bullet
\]
(\lk{proposition.17.1.27}{Proposition\nobreakspace 17.1.27\null }, \lk{corollary.13.9.4}{Corollary\nobreakspace 13.9.4\null }) is an equivalence in $\Fun(\Delta^{\op},\Spa)$.
For $n\geq1$, it is represented with a specified homotopy $\abs{\mathrm{ext}_0}\simeq\abs{\operatorname{int}}\circ\abs{j}^{-1}$ by the outward-continuation equivalence
\[
  \abs{\mathrm{ext}_0}\colon\NestR{n}[\bullet,0]\xrightarrow{\ \simeq\ }\PastR{n}_\bullet
\]
of \lk{lemma.17.1.42}{Lemma\nobreakspace 17.1.42\null }.
\end{corollary}
\begin{proof}[prf:emod-nest-degree-zero]
For $n=0$, every space in the zigzag is constant at $\ast$.
For $n\geq1$, $\operatorname{int}\colon\sNest^{\mathrm{fix}}_{a,0}=\Norm_{n,a}\xrightarrow{\cong}\Past(\FlagR{n}\times\DSt{a}\times\Delta^\bullet)$ is an isomorphism strictly natural in $[a]\in\Delta^{\op}$ (\lk{corollary.13.9.4}{Corollary\nobreakspace 13.9.4\null }), $j\colon\sNest^{\mathrm{fix}}_{a,0}\to\sNest_{a,0}$ is a weak equivalence (\lk{proposition.17.1.27}{Proposition\nobreakspace 17.1.27\null }), and \lk{lemma.17.1.42}{Lemma\nobreakspace 17.1.42\null } provides the natural simplicial homotopy $\mathrm{ext}_0\circ j\simeq\operatorname{int}$, giving $\abs{\mathrm{ext}_0}\simeq\abs{\operatorname{int}}\circ\abs{j}^{-1}$.
\end{proof}

\begin{construction}[Collar inflation and collar shrinking]
\label{con:emod-collar-inflation}
Let $n,a,k,p\geq0$.
For $n=0$, set $u_k=\id_{\Delta^0}$, and let $H_0$ and $H_1$ be the projections $\Delta^0\times\Delta^1\to\Delta^0$.
For $n\geq1$, we use \lk{notation.17.1.2}{Notation\nobreakspace 17.1.2\null }, \lk{notation.17.1.16}{Notation\nobreakspace 17.1.16\null }, and \lk{construction.17.1.32}{Construction\nobreakspace 17.1.32\null }.
Define the \emph{outer collar inflation} $u_k$ on $(\sNest_{a,k})_p$ by
\[
  u_k\bigl((B_0\boxin\cdots\boxin B_k),\,E\bigr)=\bigl((B_0\boxin\cdots\boxin B_k\boxin B_k^{+1}),\,\operatorname{ext}(E)\|_{B_k^{+1}}\bigr).
\]
For every $\alpha\in(\Delta^1)_p$ with $s=\abs{\alpha}\colon\Delta^p\to[0,1]$, define the \emph{collar-shrinking maps} $H_0$ on $(\sNest_{a,0}\times\Delta^1)_p$ and $H_1$ on $(\sNest_{a,1}\times\Delta^1)_p$ by
\begin{equations*}[rL]
  H_0\bigl((B_0,E),\alpha\bigr)&=\bigl(B_0^{+(1-s)},\,\operatorname{ext}(E)\|_{B_0^{+(1-s)}}\bigr),\\
  H_1\bigl((B_0\boxin B_1,E),\alpha\bigr)&=\bigl((B_0\boxin B_1^{+(1-s)}),\,\operatorname{ext}(E)\|_{B_1^{+(1-s)}}\bigr).
\end{equations*}
\end{construction}

\begin{lemma}[Outer collar inflation is a simplicial map natural in the directed degree]
\label{lem:emod-collar-inflation-strict}
Let $n\geq0$ and $k\geq0$, and use \lk{construction.17.1.44}{Construction\nobreakspace 17.1.44\null }.
Then $u_k$ defines a simplicial map
\[
  u_k\colon\sNest_{\bullet,k}\longrightarrow\sNest_{\bullet,k+1},
\]
strictly natural in $[a]\in\Delta^{\op}$, satisfying $d_{\mathrm{last}}\circ u_k=\id_{\sNest_{\bullet,k}}$.
\end{lemma}
\begin{proof}[prf:emod-collar-inflation-strict]
For $n=0$, every map is $\id_{\Delta^0}$.
Assume $n\geq1$, and let $(\mathbf B,E)\in(\sNest_{a,k})_p$ with $B_k(q)=\prod_{i=1}^n[\ell_{i,k}^-(q),\ell_{i,k}^+(q)]$.
For every $q\in\Delta^p$, we have $B_k(q)\boxin B_k^{+1}(q)$, and each endpoint function $q\mapsto\ell_{i,k}^\pm(q)\pm1$ is PL; hence $\mathbf B'=(B_0\boxin\cdots\boxin B_k\boxin B_k^{+1})\in(\operatorname{BoxCh}_{k+1})_p$ (\lk{construction.17.1.15}{Construction\nobreakspace 17.1.15\null }).
By \lk{corollary.17.1.34}{Corollary\nobreakspace 17.1.34\null }, $u_k(\mathbf B,E)=(\mathbf B',\operatorname{ext}(E)\|_{B_k^{+1}})\in(\sNest_{a,k+1})_p$.
For all $\alpha'\colon[a']\to[a]$ and $\sigma\colon[p']\to[p]$ in $\Delta$, putting $g=\abs{\alpha'}\times\abs{\sigma}$, we have $g^*(B_k^{+1})=(g^*B_k)^{+1}$, so \lk{lemma.17.1.41}{Lemma\nobreakspace 17.1.41\null } gives $g^*(\operatorname{ext}(E)\|_{B_k^{+1}})=\operatorname{ext}(g^*E)\|_{(g^*B_k)^{+1}}$.
Thus $u_k$ is simplicial and strictly natural in $[a]\in\Delta^{\op}$.
Finally, every open face of $B_k$ lies in $\operatorname{int}\angles{B_k^{+1}}$, so
\[
  (\operatorname{ext}(E)\|_{B_k^{+1}})\|_{B_k}=\operatorname{ext}(E)\|_{B_k}=E
\]
(\lk{section*.1381}{Lemma\nobreakspace 13.3.3\null \nobreakspace\textup{{\textup  {(i)}}\null }}, \lk{construction.17.1.32}{Construction\nobreakspace 17.1.32\null }), and $d_{\mathrm{last}}\circ u_k=\id$.
\end{proof}

\begin{definition}[Active nested boxes]
\label{def:emod-active-nested-boxes}
Let $n,a,b\geq0$.
For $n=0$, put $\sNest^{\mathrm{act}}_{a,b}=\sNest_{a,b}$.
For $n\geq1$ and $p\geq0$, let $(\mathbf B,E)\in(\sNest_{a,b})_p$ (\lk{definition.17.1.21}{Definition\nobreakspace 17.1.21\null }) and put $F_0=E\|_{B_0}$ (\lk{notation.17.1.16}{Notation\nobreakspace 17.1.16\null }).
The pair $(\mathbf B,E)$ is \emph{active} if $E=\operatorname{ext}(F_0)\|_{B_b}$ (\lk{construction.17.1.32}{Construction\nobreakspace 17.1.32\null }).
Write $(\sNest^{\mathrm{act}}_{a,b})_p\subseteq(\sNest_{a,b})_p$ for the set of active pairs.
\end{definition}

\needspace{8\baselineskip}
\begin{proposition}[Nested boxes form a non-unital category object]
\label{prop:emod-nested-boxes-segal}
Let $n\geq0$, and use \lk{notation.17.1.31}{Notation\nobreakspace 17.1.31\null }.
For all $a\geq0$ and $b\geq2$, restriction to the prefix chain $B_0\boxin\cdots\boxin B_{b-1}$ and the outer pair $B_{b-1}\boxin B_b$ is an equivalence in $\Spa$:
\[
  \NestR{n}[a,b]\xrightarrow{\;\simeq\;}\NestR{n}[a,b-1]\mathop{\times}_{\NestR{n}[a,0]}\NestR{n}[a,1].
\]
Hence $\NestR{n}\in\Cat_{\mathrm{nu}}(\Fun(\Delta^{\op},\Spa))$ (\lk{definition.14.2.5}{Definition\nobreakspace 14.2.5\null }).
\end{proposition}
\begin{proof}[prf:emod-nested-boxes-segal]
For $n=0$, every complex is $\Delta^0$.
Assume $n\geq1$ and fix $a\geq0$ and $b\geq2$.
Restricting $\phi\in(\Chart_b^{\mathrm{box}})_p$ to $[-b,b]$ gives a chart in $\Chart_{b-1}^{\mathrm{box}}$ lifting $d_{\mathrm{last}}\mathbf B$, and reparametrizing $\phi$ across $[-(b+1),-b]\cup[-b,b]\cup[b,b+1]\cong[-2,-1]\cup[-1,1]\cup[1,2]$ gives a chart in $\Chart_1^{\mathrm{box}}$ lifting $(B_{b-1}\boxin B_b)$, matching in $\Chart_0^{\mathrm{box}}$ on $B_{b-1}$.
For $m\in\{0,1,b-1,b\}$, put $\widetilde{\sNest}_{a,m}=\sNest_{a,m}\times_{\operatorname{BoxCh}_m}\Chart_m^{\mathrm{box}}\cong\sNest^{\mathrm{fix}}_{a,m}\times\Chart_m^{\mathrm{box}}$.
We obtain a commutative diagram in $\sSet$ whose rows are the Segal cospans and whose vertical maps are weak equivalences (\lk{lemma.17.1.26}{Lemma\nobreakspace 17.1.26\null }, \lk{proposition.17.1.27}{Proposition\nobreakspace 17.1.27\null }):
\[
  \dg{171}{253.87012pt}{47.45006pt}{48.96259pt}
\]
Each row also has a map from its first to its fourth term, which is not drawn.
In the first row it is restriction to the outer pair $B_{b-1}\boxin B_b$, in the second row it is the lift of this restriction given by $\phi\mapsto\phi\circ\widetilde\rho_b^{-1}$ on charts, and in the third row it is $(\widetilde\rho_b)_*$ (\lk{notation.17.1.24}{Notation\nobreakspace 17.1.24\null }).
The bottom row exhibits $\sNest^{\mathrm{fix}}_{a,b}$ as the strict pullback of Kan complexes of \lk{lemma.17.1.25}{Lemma\nobreakspace 17.1.25\null } for $m=b$ along the Kan fibration $d_{\mathrm{last}}\colon\sNest^{\mathrm{fix}}_{a,1}\to\sNest^{\mathrm{fix}}_{a,0}$, hence as a pullback in $\Spa$ (\lk{proposition.13.1.1}{Proposition\nobreakspace 13.1.1\null }).
Passing along the vertical weak equivalences proves the Segal equivalence, placing $\NestR{n}$ in $\Cat_{\mathrm{nu}}(\Fun(\Delta^{\op},\Spa))$.
\end{proof}

\begin{lemma}[Outer collar inflation gives strict right-unit data]
\label{lem:emod-collar-inflation-unit-data}
Let $n\geq0$, and use \lk{construction.17.1.44}{Construction\nobreakspace 17.1.44\null }.
The maps $H_0$ and $H_1$ define simplicial homotopies $H_0\colon\sNest_{\bullet,0}\times\Delta^1\to\sNest_{\bullet,0}$ from $d_0u_0$ to $\id$ and $H_1\colon\sNest_{\bullet,1}\times\Delta^1\to\sNest_{\bullet,1}$ from $d_1u_1$ to $\id$, strictly natural in $[a]\in\Delta^{\op}$.
For $n\geq1$, let $\pi=\mathrm{ext}_0$ (\lk{lemma.17.1.42}{Lemma\nobreakspace 17.1.42\null }); for $n=0$, let $\pi=\id_{\Delta^0}$.
Then $u_0$ is the common unit map and $u_1$ gives strict right unit data on $\sNest$ over $\pi$ (\lk{definition.14.4.6}{Definition\nobreakspace 14.4.6\null }, \lk{section*.1682}{Definition\nobreakspace 14.4.6\null \nobreakspace\textup{{\textup  {(ii)}}\null }}).
\end{lemma}
\begin{proof}[prf:emod-collar-inflation-unit-data]
For $n=0$, every complex is $\Delta^0$.
Assume $n\geq1$.
By \lk{lemma.17.1.45}{Lemma\nobreakspace 17.1.45\null }, $u_0\colon\sNest_{\bullet,0}\to\sNest_{\bullet,1}$ and $u_1\colon\sNest_{\bullet,1}\to\sNest_{\bullet,2}$ are morphisms in $\Fun(\Delta^{\op},\sSet)$ satisfying $d_1u_0=\id$ and $d_2u_1=\id$.
For $((B_0\boxin B_1),E)\in(\sNest_{a,1})_p$, we have $d_0(B_0\boxin B_1,E)=(B_1,E)$ with the same outward continuation $\operatorname{ext}(E)$, so $d_0u_1(B_0\boxin B_1,E)=((B_1\boxin B_1^{+1}),\operatorname{ext}(E)\|_{B_1^{+1}})=u_0d_0(B_0\boxin B_1,E)$.

Let $a,p\geq0$ and $\alpha\in(\Delta^1)_p$, and put $s=\abs{\alpha}\colon\Delta^p\to[0,1]$.
For every $(B_0,E)\in(\sNest_{a,0})_p$, we have $B_0(q)\subseteq B_0^{+(1-s(q))}(q)$ for all $q\in\Delta^p$ and $B_0^{+(1-s)}\in(\operatorname{BoxCh}_0)_p$, so \lk{corollary.17.1.34}{Corollary\nobreakspace 17.1.34\null } places $H_0((B_0,E),\alpha)$ in $(\sNest_{a,0})_p$.
Likewise, for every $((B_0\boxin B_1),E)\in(\sNest_{a,1})_p$, we have $B_1(q)\subseteq B_1^{+(1-s(q))}(q)$ for all $q\in\Delta^p$ and $(B_0\boxin B_1^{+(1-s)})\in(\operatorname{BoxCh}_1)_p$, so \lk{corollary.17.1.34}{Corollary\nobreakspace 17.1.34\null } places $H_1((B_0\boxin B_1,E),\alpha)$ in $(\sNest_{a,1})_p$.
For $k\in\{0,1\}$, $(\mathbf B,E)\in(\sNest_{a,k})_p$, $\alpha'\colon[a']\to[a]$, and $\sigma\colon[p']\to[p]$, putting $g=\abs{\alpha'}\times\abs{\sigma}$ and $B'=B_k^{+(1-s)}$, we have $g^*B'=(g^*B_k)^{+(1-\abs{\alpha\sigma})}$, so \lk{lemma.17.1.41}{Lemma\nobreakspace 17.1.41\null } gives $g^*(\operatorname{ext}(E)\|_{B'})=\operatorname{ext}(g^*E)\|_{g^*B'}$.
Hence $H_0$ and $H_1$ are simplicial homotopies strictly natural in $[a]\in\Delta^{\op}$, from $d_0u_0$ and $d_1u_1$ at $s=0$ to $\id$ at $s=1$.

Finally, let $((B_0\boxin B_1),E)\in(\sNest_{a,1})_p$.
For every $q\in\Delta^p$ we have $B_0(q)\boxin B_1(q)\subseteq B_1^{+(1-s(q))}(q)$, so \lk{section*.1381}{Lemma\nobreakspace 13.3.3\null \nobreakspace\textup{{\textup  {(i)}}\null }} and \lk{section*.2096}{Lemma\nobreakspace 17.1.35\null \nobreakspace\textup{{\textup  {(i)}}\null }} give
\[
  d_1H_1\bigl((B_0\boxin B_1,E),\alpha\bigr)
  =\bigl(B_0,\,(\operatorname{ext}(E)\|_{B_1^{+(1-s)}})\|_{B_0}\bigr)
  =\bigl(B_0,\,E\|_{B_0}\bigr)
  =d_1(B_0\boxin B_1,E),
\]
so $d_1H_1=\const_{d_1}$.
Since $d_0(B_0\boxin B_1,E)=(B_1,E)$ has the same outward continuation $\operatorname{ext}(E)$, restricting to $B_1^{+(1-s)}$ yields $d_0H_1((B_0\boxin B_1,E),\alpha)=(B_1^{+(1-s)},\operatorname{ext}(E)\|_{B_1^{+(1-s)}})=H_0(d_0(B_0\boxin B_1,E),\alpha)$, so $d_0H_1=H_0\circ(d_0\times\id_{\Delta^1})$.

By continuation transitivity (\lk{section*.2104}{Lemma\nobreakspace 17.1.39\null \nobreakspace\textup{{\textup  {(ii)}}\null }}), continuing the restrictions to $B^{+1}$ and $B^{+(1-s)}$ recovers the original continuation.
In particular,
\[
 \pi d_0u_0=\pi,\qquad \pi H_0=\const_\pi.
\]
Together with $d_1u_0=\id$ this verifies the endpoint identities for $u_0$.
The right Segal pair $(d_2u_1,d_0u_1)$ is strictly $(\id,u_0d_0)$ over $Y\times Y$, where $Y=\operatorname{codom}(\pi)$.
The homotopy $H_1$ is over $Y\times Y$, because $\pi d_1H_1=\const_{\pi d_1}$ and $\pi d_0H_1=\pi H_0\circ(d_0\times\id_{\Delta^1})=\const_{\pi d_0}$.
\end{proof}

\begin{lemma}[Enlarging the outer box gives a $1$-simplex with degenerate inner face]
\label{lem:emod-outward-collar-expansion}
Let $n\geq1$ and $Y\in\Past(\FlagR{n})$, and let $B_0\boxin B_1=\prod_{i=1}^n[\ell_{i,1}^-,\ell_{i,1}^+]$ be boxes such that $((B_0\boxin B_1),Y\|_{B_1})\in(\sNest_{0,1})_0$ and $Y=\operatorname{ext}(Y\|_{B_1})$ (\lk{definition.17.1.21}{Definition\nobreakspace 17.1.21\null }, \lk{construction.17.1.12}{Construction\nobreakspace 17.1.12\null }).
Let $B''=\prod_{i=1}^n[\ell_i''^-,\ell_i''^+]\supseteq B_1$ be a box, parametrize $\Delta^1$ by $s\in[0,1]$, and let $B_1^{(s)}$ be the box with endpoints $(1-s)\ell_{i,1}^\pm+s\ell_i''^\pm$.
Put $E=(Y\times\Delta^1)\|_{B_1^{(\cdot)}}$ (\lk{notation.17.1.16}{Notation\nobreakspace 17.1.16\null }).
Then $\sigma=((B_0\boxin B_1^{(s)})_s,E)$ is a $1$-simplex of $\sNest_{0,1}$ from $((B_0\boxin B_1),Y\|_{B_1})$ to $((B_0\boxin B''),Y\|_{B''})$.
Its face $d_1\sigma$ is the degenerate $1$-simplex at $(B_0,Y\|_{B_0})$, and its face $d_0\sigma$ is the path $s\mapsto(B_1^{(s)},Y\|_{B_1^{(s)}})$ in $\sNest_{0,0}$.
\end{lemma}
\begin{proof}[prf:emod-outward-collar-expansion]
Pulling $((B_0\boxin B_1),Y\|_{B_1})$ back along $\Delta^1\to\Delta^0$ gives the degenerate $1$-simplex $((B_0\boxin B_1),(Y\|_{B_1})\times\Delta^1)\in(\sNest_{0,1})_1$, whose outward continuation is $Y\times\Delta^1$ (\lk{lemma.17.1.40}{Lemma\nobreakspace 17.1.40\null }).
The moving box chain $(B_0\boxin B_1^{(s)})_s$ lies in $(\operatorname{BoxCh}_1)_1$, and $B_1\subseteq B_1^{(s)}$ for every $s\in[0,1]$.
Hence \lk{corollary.17.1.34}{Corollary\nobreakspace 17.1.34\null } places $\sigma=((B_0\boxin B_1^{(s)})_s,E)$ in $(\sNest_{0,1})_1$.
At $s=0$ and $s=1$, $\sigma$ restricts to $((B_0\boxin B_1),Y\|_{B_1})$ and $((B_0\boxin B''),Y\|_{B''})$; its face $d_1\sigma=(B_0,(Y\|_{B_0})\times\Delta^1)$ is degenerate at $(B_0,Y\|_{B_0})$ (\lk{section*.2096}{Lemma\nobreakspace 17.1.35\null \nobreakspace\textup{{\textup  {(i)}}\null }}), and its face $d_0\sigma=((B_1^{(s)})_s,E)$ is the asserted path.
\end{proof}

\section{Cluster arrays and free generation}\label{sec:emod-cluster-arrays}

This section introduces cluster arrays $\ArrCl{n}{a}{k}$, establishes their $n$-fold Segal structure and extraction map (\lk{proposition.17.2.34}{Proposition\nobreakspace 17.2.34\null }, \lk{proposition.17.2.44}{Proposition\nobreakspace 17.2.44\null }), and proves that $\Array^{\mathrm{cl}}(\FlagR{n})[a,k]$ is freely generated over $\ArrayR{n}_a$ by $\NestR{n}[a,k]$ (\lk{theorem.17.2.41}{Theorem\nobreakspace 17.2.41\null }).

\begin{construction}[Replacing boxes by normal radial atoms]
\label{con:emod-atom-replacement}
Let $n\geq1$ and $p\geq0$, let $B'\subseteq\R^n$ be a box (\lk{definition.17.1.1}{Definition\nobreakspace 17.1.1\null }), and let $F\in\Norm_{n,0,p}$ be a normal family on $B'$ over $\Delta^p$ (\lk{definition.17.1.5}{Definition\nobreakspace 17.1.5\null }).
Let $I$ be a finite set, and for every $i\in I$ let $\phi_i\in(\Chart_0^{\mathrm{box}})_p$ (\lk{construction.17.1.15}{Construction\nobreakspace 17.1.15\null }) lift a moving box $B_i(q)=\phi_i(D^n\times\{q\})$ ($q\in\Delta^p$).
Assume that:
\begin{enumerate}[label=\textup{(\arabic*)}]
  \item\ilb{item:emod-atom-replacement-disjoint}
    for every $q\in\Delta^p$, the boxes $B_i(q)$ ($i\in I$) are pairwise disjoint and satisfy $B_i(q)\boxin B'$;
  \item\ilb{item:emod-atom-replacement-collars}
    for every $i\in I$, $B_i$ is fibrewise collared in $F$ with some width $\eta_i>0$ (\lk{definition.17.1.17}{Definition\nobreakspace 17.1.17\null }) and the face-refined pullback $F_i=\phi_i^*(F\|_{B_i})$ lies in $\Norm_{n,0,p}$ on $D^n$ (\lk{definition.13.8.7}{Definition\nobreakspace 13.8.7\null });
  \item\ilb{item:emod-atom-replacement-width}
    $\delta'\in(0,1/16)$ is such that, for every $i\in I$, $8\delta'$ is a common collar width of all face families of $\partial F_i$.
\end{enumerate}
Put $U_{\mathrm{out}}=(B'\times\Delta^p)\setminus\bigcup_{i\in I}\angles{B_i}$, and for each $i\in I$ let $A_i=(\phi_i)_*\operatorname{RAtom}^{\mathrm{pc}}(\partial F_i,\delta')$ on $\angles{B_i}$ (\lk{definition.15.2.31}{Definition\nobreakspace 15.2.31\null }, \lk{lemma.15.2.32}{Lemma\nobreakspace 15.2.32\null }) and let $h_i=\operatorname{ext}_1(\phi_i)$ be the slope-$1$ extension of $\phi_i$ (\lk{construction.17.1.18}{Construction\nobreakspace 17.1.18\null }).
Choose $\varepsilon_i\in(0,\min\{\tfrac12,\delta'/2\})$ for $i\in I$ such that the open sets $h_i(\operatorname{int}(D_{1+\varepsilon_i})\times\Delta^p)$ are pairwise disjoint and contained in $\operatorname{int}(B')\times\Delta^p$, and such that $D_1$ is collared with width $\varepsilon_i$ in $h_i^*\operatorname{ext}(F)$ (\lk{construction.17.1.12}{Construction\nobreakspace 17.1.12\null }, \lk{definition.17.1.6}{Definition\nobreakspace 17.1.6\null }).
Such widths exist by \lk{lemma.17.2.2}{Lemma\nobreakspace 17.2.2\null }.
Put
\[
  O=(B'\times\Delta^p)\setminus\bigcup_{i\in I}h_i(D_{1-\varepsilon_i}\times\Delta^p).
\]
Let $\operatorname{AtRep}_{\delta'}(F;\phi)$ be the partition of $B'\times\Delta^p$ into the classes of the equivalence relation generated by lying in one member of $F|_O$ or in one member of $A_i|_{\operatorname{int}\angles{B_i}}$ for some $i\in I$.
When $I=\{i_0\}$ and $\phi_{i_0}$ is the coordinatewise affine identification of $D^n\times\Delta^p$ with $B\times\Delta^p$ for a box $B\boxin B'$, write $\operatorname{AtRep}_{\delta'}(F;B)$.
\end{construction}

\begin{lemma}[Atom replacement produces a normal family]
\label{lem:emod-atom-replacement-normal}
In the setting of \lk{construction.17.2.1}{Construction\nobreakspace 17.2.1\null }, widths $\varepsilon_i$ with the required properties exist, and $H=\operatorname{AtRep}_{\delta'}(F;\phi)$ does not depend on them.
The family $H$ belongs to $\Norm_{n,0,p}$ on $B'$ and satisfies $\partial H=\partial F$.
It agrees with $F$ on an open neighbourhood of $(B'\times\Delta^p)\setminus\bigcup_{i\in I}\operatorname{int}\angles{B_i}$, and in particular on $U_{\mathrm{out}}$.
For every $i\in I$, the box $B_i$ is fibrewise collared in $H$, and $H\|_{B_i}=A_i$.
For every map $\sigma\colon[p']\to[p]$ in $\Delta$,
\[
  \abs{\sigma}^*\operatorname{AtRep}_{\delta'}(F;\phi)=\operatorname{AtRep}_{\delta'}\bigl(\abs{\sigma}^*F;\sigma^*\phi\bigr).
\]
\end{lemma}
\begin{proof}[prf:emod-atom-replacement-normal]
Put $T_i=\operatorname{RAtom}^{\mathrm{pc}}(\partial F_i,\delta')$ and $G_i=h_i^*\operatorname{ext}(F)$ for $i\in I$.

\emph{Step~1: the widths exist.}
The homeomorphism $h_i$ maps $D_1\times\Delta^p$ onto $\angles{B_i}$ (\lk{lemma.17.1.19}{Lemma\nobreakspace 17.1.19\null }).
The graphs $\angles{B_i}$ are compact, pairwise disjoint, and contained in $\operatorname{int}(B')\times\Delta^p$.
Hence the sets $h_i(D_{1+\varepsilon_i}\times\Delta^p)$ are pairwise disjoint and contained in $\operatorname{int}(B')\times\Delta^p$ for all sufficiently small $\varepsilon_i$.
The open sets $W_{J,\eta_i}^\epsilon(B_i(q))$ are contained in $B'$, hence in $\operatorname{int}(B')$, where $F$ and $\operatorname{ext}(F)$ agree (\lk{section*.2068}{Lemma\nobreakspace 17.1.13\null \nobreakspace\textup{{\textup  {(i)}}\null }}).
So $B_i$ is fibrewise collared in $\operatorname{ext}(F)$, and $D_1$ is collared in $G_i$ with all sufficiently small widths (\lk{section*.2086}{Lemma\nobreakspace 17.1.28\null \nobreakspace\textup{{\textup  {(ii)}}\null }}, \lk{lemma.17.1.9}{Lemma\nobreakspace 17.1.9\null }).

\emph{Step~2: $F$ and $A_i$ agree on $O\cap\operatorname{int}\angles{B_i}$.}
The family $G_i$ is flagged-stratified (\lk{section*.2072}{Lemma\nobreakspace 17.1.14\null \nobreakspace\textup{{\textup  {(ii)}}\null }}, \lk{lemma.17.1.19}{Lemma\nobreakspace 17.1.19\null }, \lk{proposition.13.5.3}{Proposition\nobreakspace 13.5.3\null }), and $G_i\|_{D_1}=\phi_i^*(F\|_{B_i})=F_i$ (\lk{section*.1381}{Lemma\nobreakspace 13.3.3\null \nobreakspace\textup{{\textup  {(i)}}\null }}).
Let $1\leq j\leq n$ and $\epsilon\in\{-,+\}$, and write $W=W_{\{j\},\varepsilon_i}^\epsilon(D_1)$.
By \lk{section*.2065}{Lemma\nobreakspace 17.1.10\null \nobreakspace\textup{{\textup  {(ii)}}\null }}, $G_i$ is on $W\times\Delta^p$ the product of the interior of $(F_i)_{\{j\}}^\epsilon$ with the interval $\{\abs{x_j-\epsilon}<\varepsilon_i\}$.
By \lk{lemma.15.2.32}{Lemma\nobreakspace 15.2.32\null }, $T_i$ has boundary $\partial F_i$ and collar width $\delta'/2>\varepsilon_i$, so on $(W\cap\operatorname{int}(D_1))\times\Delta^p$ it is the product of the same interior with $\{0<1-\epsilon x_j<\varepsilon_i\}$ (\lk{definition.13.8.6}{Definition\nobreakspace 13.8.6\null }).
Hence $G_i$ and $T_i$ agree on $(W\cap\operatorname{int}(D_1))\times\Delta^p$.
These sets cover $(\operatorname{int}(D_1)\setminus D_{1-\varepsilon_i})\times\Delta^p$, so $G_i$ and $T_i$ agree there (\lk{lemma.13.3.5}{Lemma\nobreakspace 13.3.5\null }).
Applying $h_i$, which equals $\phi_i$ on $D_1\times\Delta^p$, proves the claim.

\emph{Step~3: gluing.}
The open sets $O$ and $\operatorname{int}\angles{B_i}$ ($i\in I$) cover the compact polyhedron $B'\times\Delta^p$, and the sets $\operatorname{int}\angles{B_i}$ are pairwise disjoint.
The restrictions $F|_O$ and $A_i|_{\operatorname{int}\angles{B_i}}$ lie in $\PLStrat$ (\lk{lemma.11.2.36}{Lemma\nobreakspace 11.2.36\null }) and agree on overlaps by Step~2.
By \lk{lemma.13.3.6}{Lemma\nobreakspace 13.3.6\null }, $H$ is the unique object of $\PLStrat$ on $B'\times\Delta^p$ with
\[
  H|_O=F|_O,
  \qquad
  H|_{\operatorname{int}\angles{B_i}}=A_i|_{\operatorname{int}\angles{B_i}}
  \quad(i\in I).
\]
Decreasing the widths $\varepsilon_i$ shrinks $O$, so uniqueness gives the same family $H$.
Comparing two choices of widths with their minimum shows that $H$ does not depend on the choice.

The set $O$ is an open neighbourhood of the complement of $\bigcup_{i\in I}\operatorname{int}\angles{B_i}$.
In particular, $H$ and $F$ agree on the open faces of $B_i$ other than its interior, and there $F\|_{B_i}$ agrees with $A_i$ because $\partial T_i=\partial F_i$.
Hence $H\|_{B_i}=A_i$.
By compactness, $W_{J,\eta}^\epsilon(B_i(q))\times\{q\}\subseteq O$ for all sufficiently small $\eta>0$, all faces $(J,\epsilon)\in\cF_n$, and all $q\in\Delta^p$.
So $B_i$ is fibrewise collared in $H$, because it is so in $F$ (\lk{section*.2058}{Lemma\nobreakspace 17.1.7\null \nobreakspace\textup{{\textup  {(ii)}}\null }}).

\emph{Step~4: normality.}
Near the boundary of $B'$ the families $H$ and $F$ agree, so $H$ refines the open faces of $B'$, every sufficiently small collar width of $F$ is one of $H$, and $\partial H=\partial F$.
The restrictions of $H$ to $O\cap(\operatorname{int}(B')\times\Delta^p)$ and to $\operatorname{int}\angles{B_i}$ are flagged-stratified, the latter by \lk{proposition.13.5.3}{Proposition\nobreakspace 13.5.3\null } for $\phi_i$ and $T_i$.
Hence $H$ has a row chart at every point of $\operatorname{int}(B')\times\Delta^p$, and $H^\circ$ is flagged-stratified (\lk{lemma.13.4.45}{Lemma\nobreakspace 13.4.45\null }).
So $H\in\Norm_{n,0,p}$ on $B'$ (\lk{definition.13.8.7}{Definition\nobreakspace 13.8.7\null }).

\emph{Step~5: base change.}
The hypotheses of \lk{construction.17.2.1}{Construction\nobreakspace 17.2.1\null } pass to $\abs{\sigma}^*F$ and $\sigma^*\phi$ with the same numbers $\eta_i$, $\delta'$, and $\varepsilon_i$ (\lk{section*.1553}{Theorem\nobreakspace 13.9.1\null \nobreakspace\textup{{\textup  {(iv)}}\null }}, \lk{section*.2057}{Lemma\nobreakspace 17.1.7\null \nobreakspace\textup{{\textup  {(i)}}\null }}).
By \lk{section*.1997}{Proposition\nobreakspace 15.2.28\null \nobreakspace\textup{{\textup  {(i)}}\null }} and \lk{section*.1970}{Lemma\nobreakspace 15.1.47\null \nobreakspace\textup{{\textup  {(ii)}}\null }}, $\abs{\sigma}^*T_i=\operatorname{RAtom}^{\mathrm{pc}}(\abs{\sigma}^*\partial F_i,\delta')$.
The preimages of $O$ and $\operatorname{int}\angles{B_i}$ under $\id\times\abs{\sigma}$ are the corresponding sets for $\sigma^*\phi$.
On these preimages both sides of the asserted identity restrict to $\abs{\sigma}^*F$ and $\abs{\sigma}^*A_i$ (\lk{section*.1381}{Lemma\nobreakspace 13.3.3\null \nobreakspace\textup{{\textup  {(i)}}\null }}), so they are equal by \lk{lemma.13.3.5}{Lemma\nobreakspace 13.3.5\null }.
\end{proof}

\begin{definition}[Cluster arrays]
\label{def:emod-cluster-arrays}
Let $n\geq1$, $a\geq0$, and $k\geq-1$, and let $m=(m_1,\ldots,m_n)\in(\Delta_{\inj}^{\op})^n$ (\lk{definition.14.4.2}{Definition\nobreakspace 14.4.2\null }).
For $k=-1$, put $\arrCl{n}{a}{-1}{m}=\Mov^{\geq0}_{n,a}(m)$.
For $k\geq0$ and $p\geq0$, a \emph{cluster} is a moving box chain $\mathbf B=(B_0\boxin\cdots\boxin B_k)\in(\operatorname{BoxCh}_k)_p$ (\lk{construction.17.1.15}{Construction\nobreakspace 17.1.15\null }).
Let $\arrCl{n}{a}{k}{m}_p$ be the set of triples $(a_{\mathrm{grid}},E,\mathcal K)$ consisting of $(a_{\mathrm{grid}},E)\in\Mov^{\geq0}_{n,a}(m)_p$ (\lk{section*.1671}{Definition\nobreakspace 14.4.2\null \nobreakspace\textup{{\textup  {(2)}}\null }}) and a finite (possibly empty) set $\mathcal K\subseteq(\operatorname{BoxCh}_k)_p$ of clusters such that:
\begin{enumerate}[label=\textup{(\arabic*)}]
  \item\ilb{item:emod-cluster-arrays-lies-unique-top-grid-cell}
    for every $\mathbf B\in\mathcal K$, there is a unique top grid cell $Q_{\mathbf B}$ of $a_{\mathrm{grid}}$ with $B_k(q)\boxin Q_{\mathbf B}(q)$ for all $q\in\Delta^p$;
  \item\ilb{item:emod-cluster-arrays-distinct-boxes-disjoint}
    for all distinct $\mathbf B,\mathbf B'\in\mathcal K$ and all $q\in\Delta^p$, $B_k(q)\cap B'_k(q)=\varnothing$;
  \item\ilb{item:emod-cluster-arrays-strict-collars-around-chain}
    for every $\mathbf B\in\mathcal K$, $((B_0\boxin\cdots\boxin B_k\boxin Q_{\mathbf B}),\,E\|_{Q_{\mathbf B}})\in(\sNest_{a,k+1})_p$ (\lk{definition.17.1.21}{Definition\nobreakspace 17.1.21\null }).
\end{enumerate}
Here $E\|_Q$ denotes the member of the family $E$ at a top grid cell $Q$, and we write $E\|_B=(E\|_Q)\|_B$ for every moving box $B$ with $B(q)\boxin Q(q)$ for all $q\in\Delta^p$ (\lk{notation.17.1.16}{Notation\nobreakspace 17.1.16\null }).
For $k,r\geq0$, write $(\arrCl{n}{a}{k}{m})^{(r)}_p\subseteq\arrCl{n}{a}{k}{m}_p$ for the subset of triples with $\abs{\mathcal K}=r$.
\end{definition}

\begin{construction}[Operators on cluster arrays]
\label{con:emod-cluster-array-operators}
Let $n\geq1$, $a\geq0$, $k\geq0$, $m\in(\Delta_{\inj}^{\op})^n$, and $p\geq0$, and let $(a_{\mathrm{grid}},E,\mathcal K)\in\arrCl{n}{a}{k}{m}_p$ (\lk{definition.17.2.3}{Definition\nobreakspace 17.2.3\null }).
\begin{enumerate}[label=\textup{(\arabic*)}]
  \item\ilb{item:emod-cluster-array-operators-ext-dir}
    We use the operators on moving arrays of \lk{section*.1676}{Construction\nobreakspace 14.4.4\null \nobreakspace\textup{{\textup  {(1)}}\null }}.
    For $\sigma\colon[p']\to[p]$ in $\Delta$, put $\sigma^*(a_{\mathrm{grid}},E,\mathcal K)=(\sigma^*a_{\mathrm{grid}},\sigma^*E,\{\sigma^*\mathbf B:\mathbf B\in\mathcal K\})$.
    For $\alpha\colon[a']\to[a]$ in $\Delta$, put $\alpha^*(a_{\mathrm{grid}},E,\mathcal K)=(a_{\mathrm{grid}},\alpha^*E,\mathcal K)$.
  \item\ilb{item:emod-cluster-array-operators-grid}
    Let $\gamma_i\colon[m'_i]\to[m_i]$ be a map in $\Delta_{\inj}$ for every $1\leq i\leq n$.
    Together, these maps form an arrow $\gamma\colon m\to m'$ in $(\Delta_{\inj}^{\op})^n$.
    Let $(a'_{\mathrm{grid}},E')=\gamma^*(a_{\mathrm{grid}},E)\in\Mov^{\geq0}_{n,a}(m')_p$ be obtained by applying \lk{section*.1677}{Construction\nobreakspace 14.4.4\null \nobreakspace\textup{{\textup  {(2)}}\null }} in every coordinate, so that $a'_{i,j}=a_{i,\gamma_i(j)}$ for $0\leq j\leq m'_i$.
    Let $R_\gamma(q)=\prod_{i=1}^n[a_{i,\gamma_i(0)}(q),a_{i,\gamma_i(m'_i)}(q)]$ be the restricted root rectangle, and put
    \[
      \gamma^*(a_{\mathrm{grid}},E,\mathcal K)
      =\bigl(a'_{\mathrm{grid}},\,E',\,\{\mathbf B\in\mathcal K:B_k(q)\subseteq R_\gamma(q)\text{ for all }q\in\Delta^p\}\bigr).
    \]
  \item\ilb{item:emod-cluster-array-operators-nesting}
    For $\theta\colon[k']\to[k]$ in $\Delta_{\inj}$ ($k'\geq0$), put
    \[
      \theta^*(a_{\mathrm{grid}},E,\mathcal K)
      =\bigl(a_{\mathrm{grid}},\,E,\,\{(B_{\theta(0)}\boxin\cdots\boxin B_{\theta(k')}):\mathbf B\in\mathcal K\}\bigr).
    \]
    For the unique map $[-1]\to[k]$ in $\Delta_{+,\inj}$, put $(a_{\mathrm{grid}},E,\mathcal K)\mapsto(a_{\mathrm{grid}},E)\in\Mov^{\geq0}_{n,a}(m)_p=\arrCl{n}{a}{-1}{m}_p$.
\end{enumerate}
\end{construction}

\begin{lemma}[Operators preserve cluster arrays]
\label{lem:emod-cluster-array-operators-defined}
For $n\geq1$, the operators of \lk{construction.17.2.4}{Construction\nobreakspace 17.2.4\null } preserve $\arrCl{n}{a}{k}{m}_p$ and define a functor
\[
  \ArrCl{n}{\bullet}{\bullet}\colon\Delta^{\op}\times\Delta_{+,\inj}^{\op}\times(\Delta_{\inj}^{\op})^n\longrightarrow\sSet.
\]
In \lk{section*.2122}{Construction\nobreakspace 17.2.4\null \nobreakspace\textup{{\textup  {(2)}}\null }}, $\gamma^*$ retains a cluster $\mathbf B\in\mathcal K$ with $Q_{\mathbf B}=\prod_{i=1}^n[a_{i,j_i-1},a_{i,j_i}]$ if and only if $\gamma_i(0)<j_i\leq\gamma_i(m'_i)$ for every $1\leq i\leq n$.
In particular, deleting interior separators of $a_{\mathrm{grid}}$ retains every cluster.
\end{lemma}
\begin{proof}[prf:emod-cluster-array-operators-defined]
On the underlying moving arrays, the external, directed, and grid operators are those of \lk{lemma.14.4.5}{Lemma\nobreakspace 14.4.5\null } at threshold $0$, and the nesting operators act as the identity.
This settles the case $k=-1$.

Let $(a_{\mathrm{grid}},E,\mathcal K)\in\arrCl{n}{a}{k}{m}_p$ with $k\geq0$, and for $\mathbf B\in\mathcal K$ write $Q_{\mathbf B}=\prod_{i=1}^n[a_{i,j_i-1},a_{i,j_i}]$ with $1\leq j_i\leq m_i$.
External pullback along $\sigma\colon[p']\to[p]$ and directed row-refined base change along $\alpha\colon[a']\to[a]$ preserve \lk{section*.2118}{Definition\nobreakspace 17.2.3\null \nobreakspace\textup{{\textup  {(1)}}\null }} and \lk{section*.2119}{Definition\nobreakspace 17.2.3\null \nobreakspace\textup{{\textup  {(2)}}\null }} fibrewise, and preserve \lk{section*.2120}{Definition\nobreakspace 17.2.3\null \nobreakspace\textup{{\textup  {(3)}}\null }} by \lk{lemma.17.1.30}{Lemma\nobreakspace 17.1.30\null }.
For $\theta\colon[k']\to[k]$ in $\Delta_{\inj}$ ($k'\geq0$), each restricted cluster $\theta^*\mathbf B$ has outer box $B_{\theta(k')}\subseteq B_k\boxin Q_{\mathbf B}$, so \lk{section*.2118}{\textup{{\textup  {(1)}}\null }} and \lk{section*.2119}{\textup{{\textup  {(2)}}\null }} hold (in particular, distinct clusters stay disjoint and hence distinct), and applying $(\theta\sqcup\{k'+1\mapsto k+1\})^*$ in $\sNest$ (\lk{lemma.17.1.30}{Lemma\nobreakspace 17.1.30\null }) preserves \lk{section*.2120}{\textup{{\textup  {(3)}}\null }}.

Now let $\gamma$ be as in \lk{section*.2122}{Construction\nobreakspace 17.2.4\null \nobreakspace\textup{{\textup  {(2)}}\null }}, and put $(a'_{\mathrm{grid}},E',\mathcal K')=\gamma^*(a_{\mathrm{grid}},E,\mathcal K)$.
Let $\mathbf B\in\mathcal K$.
If $\gamma_i(0)<j_i\leq\gamma_i(m'_i)$ for every $i$, then $Q_{\mathbf B}(q)\subseteq R_\gamma(q)$ for every $q\in\Delta^p$, so $\mathbf B\in\mathcal K'$.
If $j_i\leq\gamma_i(0)$ for some $i$, then every $x\in B_k(q)$ satisfies $x_i<a_{i,j_i}(q)\leq a_{i,\gamma_i(0)}(q)$, so $\mathbf B\notin\mathcal K'$.
If $j_i>\gamma_i(m'_i)$ for some $i$, then every $x\in B_k(q)$ satisfies $x_i>a_{i,j_i-1}(q)\geq a_{i,\gamma_i(m'_i)}(q)$, so again $\mathbf B\notin\mathcal K'$.
This proves the stated criterion, and $\mathcal K'=\varnothing$ if some $m'_i=0$.

Let $\mathbf B\in\mathcal K'$.
Since every $\gamma_i$ is strictly increasing, there are unique indices $1\leq h_i\leq m'_i$ with $\gamma_i(h_i-1)<j_i\leq\gamma_i(h_i)$.
Hence $Q_{\mathbf B}$ lies in the top grid cell $Q'_{\mathbf B}=\prod_{i=1}^n[a'_{i,h_i-1},a'_{i,h_i}]$ of $a'_{\mathrm{grid}}$ and in no other, and $B_k(q)\boxin Q'_{\mathbf B}(q)$ for all $q\in\Delta^p$.
This verifies~\lk{section*.2118}{\textup{{\textup  {(1)}}\null }}, and condition~\lk{section*.2119}{\textup{{\textup  {(2)}}\null }} holds since $\mathcal K'\subseteq\mathcal K$.
For~\lk{section*.2120}{\textup{{\textup  {(3)}}\null }}, because $(a'_{\mathrm{grid}},E')\in\Mov^{\geq0}_{n,a}(m')_p$, restricting a chart tuple of $a'_{\mathrm{grid}}$ to $Q'_{\mathbf B}$ shows that $((Q'_{\mathbf B}),E'\|_{Q'_{\mathbf B}})\in(\sNest_{a,0})_p$.
By~\lk{section*.2120}{\textup{{\textup  {(3)}}\null }} for $(a_{\mathrm{grid}},E,\mathcal K)$ and \lk{section*.2088}{Lemma\nobreakspace 17.1.29\null \nobreakspace\textup{{\textup  {(i)}}\null }}, there exists $\eta>0$ such that, for every $0\leq r\leq k$ and every $q\in\Delta^p$, $B_r(q)^{+\eta}\subseteq\operatorname{int}(Q_{\mathbf B}(q))\subseteq\operatorname{int}(Q'_{\mathbf B}(q))$ and $B_r$ is fibrewise collared in $E\|_{Q_{\mathbf B}}$ with width $\eta$.
In a chart of $Q'_{\mathbf B}$, the family $E'\|_{Q'_{\mathbf B}}$ is obtained from the cells of $E$ in $Q'_{\mathbf B}$ by normal facet gluing across the forgotten separators, one at a time (\lk{section*.1677}{Construction\nobreakspace 14.4.4\null \nobreakspace\textup{{\textup  {(2)}}\null }}).
The set $\operatorname{int}\angles{Q_{\mathbf B}}$ lies on one open side of each separator, and there each gluing restricts to the family it was formed from (\lk{section*.1653}{Lemma\nobreakspace 14.3.6\null \nobreakspace\textup{{\textup  {(iii)}}\null }}).
Thus $E'\|_{Q'_{\mathbf B}}$ and $E\|_{Q_{\mathbf B}}$ coincide on $\operatorname{int}\angles{Q_{\mathbf B}}$.
By \lk{section*.2058}{Lemma\nobreakspace 17.1.7\null \nobreakspace\textup{{\textup  {(ii)}}\null }}, every $B_r$ ($0\leq r\leq k$) is fibrewise collared in $E'\|_{Q'_{\mathbf B}}$ with width $\eta$, so \lk{section*.2088}{Lemma\nobreakspace 17.1.29\null \nobreakspace\textup{{\textup  {(i)}}\null }} places $((B_0\boxin\cdots\boxin B_k\boxin Q'_{\mathbf B}),E'\|_{Q'_{\mathbf B}})$ in $(\sNest_{a,k+1})_p$.

It remains to check the functor identities on clusters.
External operators, directed operators, and nesting operators along maps $[k']\to[k]$ with $k'\geq0$ do not change the indices $j_i$, so they commute with the grid operators.
For a second family of maps $\gamma'_i\colon[m''_i]\to[m'_i]$ in $\Delta_{\inj}$, the choice of $h_i$ gives
\[
  \gamma'_i(0)<h_i\leq\gamma'_i(m''_i)
  \quad\Longleftrightarrow\quad
  \gamma_i(\gamma'_i(0))<j_i\leq\gamma_i(\gamma'_i(m''_i)).
\]
A cluster satisfying the right-hand condition for every $i$ is retained by $\gamma^*$, so the grid operators compose.
The augmentation forgets the clusters and therefore commutes with all operators.
The remaining identities hold because external operators compose the endpoint functions with $\abs{\sigma}$, directed operators fix $\mathcal K$, and nesting operators select boxes.
\end{proof}

\begin{notation}[The $1$-truncated commutative monoid and its bar nerve]
\label{not:emod-truncated-monoid}
For every simplicial set $S$, write $\operatorname{Tr}_1(S)=\Delta^0\amalg S\amalg\Delta^0$ for the simplicial set with summands $\{0\}$, $S$, and $\{\infty\}$, equipped with the commutative monoid operation
\[
  0+u=u+0=u,
  \qquad
  \infty+u=u+\infty=\infty,
  \qquad
  x+y=\infty
  \qquad(u\in\operatorname{Tr}_1(S),\ x,y\in S).
\]
For $n\geq1$, write $\operatorname{Bar}_n(\operatorname{Tr}_1(S))\colon(\Delta^{\op})^n\to\sSet$ for its strict $n$-fold bar nerve, whose value at $(m_1,\ldots,m_n)$ is $\operatorname{Tr}_1(S)^{m_1\cdots m_n}$ (and $\Delta^0$ when some $m_i=0$).
Realization preserves finite products, and $0$ is the only unit of $\abs{\operatorname{Tr}_1(S)}$, so the realization of this nerve represents $N_n(\Bdeloop{n}\abs{\operatorname{Tr}_1(S)})$ (\lk{construction.2.3.6}{Construction\nobreakspace 2.3.6\null }, \lk{definition.2.3.10}{Definition\nobreakspace 2.3.10\null }).
\end{notation}

\begin{construction}[Cluster extraction]
\label{con:emod-cluster-extraction}
Let $n\geq1$ and $a,k\geq0$, and use \lk{definition.17.2.3}{Definition\nobreakspace 17.2.3\null } and \lk{notation.17.2.6}{Notation\nobreakspace 17.2.6\null }.
For every $m\in(\Delta_{\inj}^{\op})^n$ and $p\geq0$, define the \emph{cluster-extraction map}
\[
  \operatorname{extr}_k\colon\ArrCl{n}{a}{k}\longrightarrow\operatorname{Bar}_n\bigl(\operatorname{Tr}_1(\sNest_{a,k})\bigr)\big|_{(\Delta_{\inj}^{\op})^n}
\]
by assigning to each $1^n$-cell $Q$ of $(a_{\mathrm{grid}},E,\mathcal K)\in\arrCl{n}{a}{k}{m}_p$ the element
\[
  Q\longmapsto
  \left\{\begin{equations*}[l'l][t]
    0, & \text{if $Q$ contains no cluster of $\mathcal K$,}\\
    (\mathbf B,\,E\|_{B_k})\in(\sNest_{a,k})_p, & \text{if $Q$ contains a unique cluster $\mathbf B\in\mathcal K$,}\\
    \infty, & \text{if $Q$ contains at least two clusters of $\mathcal K$,}
  \end{equations*}\right.
\]
and the unique point of $\Delta^0$ when some $m_i=0$.
\end{construction}

\begin{lemma}[Cluster counts are locally constant]
\label{lem:emod-cluster-count}
Let $n\geq1$, $a,k\geq0$, and $m\in(\Delta_{\inj}^{\op})^n$ (\lk{definition.17.2.3}{Definition\nobreakspace 17.2.3\null }).
For every $r\geq0$, $(\arrCl{n}{a}{k}{m})^{(r)}$ is a union of connected components of $\arrCl{n}{a}{k}{m}$.
The assignment $(a_{\mathrm{grid}},E)\mapsto(a_{\mathrm{grid}},E,\varnothing)$ defines an isomorphism $\Mov^{\geq0}_{n,a}(m)\cong(\arrCl{n}{a}{k}{m})^{(0)}$, by which we identify the two simplicial sets.
\end{lemma}
\begin{proof}[prf:emod-cluster-count]
An external operator pulls each cluster back to a cluster (\lk{construction.17.2.4}{Construction\nobreakspace 17.2.4\null }).
By \lk{section*.2119}{Definition\nobreakspace 17.2.3\null \nobreakspace\textup{{\textup  {(2)}}\null }}, distinct clusters remain disjoint at every parameter, hence distinct, so external operators preserve $\abs{\mathcal K}$.
Thus $(\arrCl{n}{a}{k}{m})^{(r)}$ is a simplicial subset whose complement is also a simplicial subset, hence a union of connected components.
When $\mathcal K=\varnothing$, conditions~\lk{section*.2118}{\textup{{\textup  {(1)}}\null }}--\lk{section*.2120}{\textup{{\textup  {(3)}}\null }} of \lk{definition.17.2.3}{Definition\nobreakspace 17.2.3\null } are vacuous, so forgetting the empty set of clusters is inverse to the stated assignment.
\end{proof}

\begin{lemma}[One-cluster arrays are nested boxes]
\label{lem:emod-single-cluster-nested-boxes}
Let $n\geq1$ and $a,k\geq0$ (\lk{definition.17.2.3}{Definition\nobreakspace 17.2.3\null }).
The assignment $(a_{\mathrm{grid}},E,\{\mathbf B\})\mapsto((B_0\boxin\cdots\boxin B_k\boxin Q_{\mathbf B}),\,E\|_{Q_{\mathbf B}})$ defines an isomorphism of simplicial sets
\[
  \Theta\colon(\arrCl{n}{a}{k}{1^n})^{(1)}\xrightarrow{\;\cong\;}\sNest^I_{a,k+1}
\]
satisfying $\Theta\circ\alpha^*=\alpha^*\circ\Theta$ for every $\alpha\colon[a']\to[a]$ in $\Delta$ and $\Theta\circ\theta^*=(\theta\sqcup\{k'+1\mapsto k+1\})^*\circ\Theta$ for every $\theta\colon[k']\to[k]$ in $\Delta_{\inj}$ ($k'\geq0$).
\end{lemma}
\begin{proof}[prf:emod-single-cluster-nested-boxes]
A grid $a_{\mathrm{grid}}\in(\operatorname{List}_1)_p^n$ has a single top cell $Q$ with endpoint functions $0\leq a_{i,0}<a_{i,1}\leq1$ (\lk{definition.14.4.1}{Definition\nobreakspace 14.4.1\null }), and the compatible family $E$ is determined by $E\|_Q$.
For a single cluster $\mathbf B$, we have $Q_{\mathbf B}=Q$, condition~\lk{section*.2118}{Definition\nobreakspace 17.2.3\null \nobreakspace\textup{{\textup  {(1)}}\null }} says $B_k\boxin Q$, and condition~\lk{section*.2119}{Definition\nobreakspace 17.2.3\null \nobreakspace\textup{{\textup  {(2)}}\null }} is vacuous.
Hence $(B_0\boxin\cdots\boxin B_k\boxin Q)$ lies in $\operatorname{BoxCh}_{k+1}^I$ (\lk{section*.2076}{Construction\nobreakspace 17.1.15\null \nobreakspace\textup{{\textup  {(3)}}\null }}), and condition~\lk{section*.2120}{Definition\nobreakspace 17.2.3\null \nobreakspace\textup{{\textup  {(3)}}\null }} says that $\Theta$ lands in $\sNest^I_{a,k+1}$.
The map $\Theta$ is injective, since $Q$ and $E\|_Q$ recover $a_{\mathrm{grid}}$ and $E$.

For surjectivity, let $((B_0\boxin\cdots\boxin B_{k+1}),E')\in(\sNest^I_{a,k+1})_p$.
The endpoint functions of $B_{k+1}$ form a grid $a_{\mathrm{grid}}\in(\operatorname{List}_1)_p^n$.
Let $\phi\in(\Chart_{k+1}^{\mathrm{box}})_p$ lift the chain with $\phi^*E'\in(\sNest^{\mathrm{fix}}_{a,k+1})_p$ (\lk{definition.17.1.21}{Definition\nobreakspace 17.1.21\null }), and let $\psi$ be its restriction to $D_{k+2}$ precomposed with the affine identification $[0,1]\cong[-(k+2),k+2]$.
Then $\psi$ is a chart tuple of $a_{\mathrm{grid}}$ and $\psi^*E'$ is normal (\lk{section*.1651}{Lemma\nobreakspace 14.3.6\null \nobreakspace\textup{{\textup  {(i)}}\null }}).
Hence $E'$ with its restrictions to the faces of $B_{k+1}$ gives $(a_{\mathrm{grid}},E')\in\Mov^{\geq0}_{n,a}(1^n)_p$ (\lk{definition.14.3.12}{Definition\nobreakspace 14.3.12\null }), and $(a_{\mathrm{grid}},E',\{(B_0\boxin\cdots\boxin B_k)\})$ is a preimage under $\Theta$.
On both sides, external operators act by pullback, directed operators act by row-refined base change, and $\theta$ acts by restricting the chain along $\theta\sqcup\{k'+1\mapsto k+1\}$, so $\Theta\circ\alpha^*=\alpha^*\circ\Theta$ and $\Theta\circ\theta^*=(\theta\sqcup\{k'+1\mapsto k+1\})^*\circ\Theta$.
\end{proof}

\begin{lemma}[Atom replacement in nested boxes is normal]
\label{lem:emod-atomic-replacement-defined}
Let $n\geq1$ and $a,k,p\geq0$, let $(\mathbf B,E)\in(\sNest_{a,k+1})_p$, and let $\phi\in(\Chart_{k+1}^{\mathrm{box}})_p$ lift $\mathbf B$ (\lk{definition.17.1.21}{Definition\nobreakspace 17.1.21\null }, \lk{lemma.17.1.26}{Lemma\nobreakspace 17.1.26\null }).
Let $\alpha\colon D^n\xrightarrow{\cong}D_{k+1}$ be the coordinatewise affine identification, and put $F=\alpha^*(e_0^*(\phi^*E)\|_{D_{k+1}})$.
Then $F\in\Norm_{n,0,p}$ on $D^n$, and for every $q\in\Delta^p$ and every $\delta'\in(0,1/16)$ such that $8\delta'$ is a common collar width of all face families of $\partial F$, the data $(e_0^*(\phi^*E)_q,D_{k+1},\delta')$ satisfy \lk{construction.17.2.1}{Construction\nobreakspace 17.2.1\null }, so $\operatorname{AtRep}_{\delta'}(e_0^*(\phi^*E)_q;D_{k+1})\in\Norm_{n,0,0}$ on $D_{k+2}$.
\end{lemma}
\begin{proof}[prf:emod-atomic-replacement-defined]
By \lk{lemma.17.1.22}{Lemma\nobreakspace 17.1.22\null }, $\phi^*E\in(\sNest^{\mathrm{fix}}_{a,k+1})_p$, so $D_{k+1}$ is collared in $\phi^*E$, and \lk{section*.2064}{Lemma\nobreakspace 17.1.10\null \nobreakspace\textup{{\textup  {(i)}}\null }} gives $(\phi^*E)\|_{D_{k+1}}\in\Norm_{n,a,p}$ on $D_{k+1}$.
Base change along $e_0$ and along $\{q\}\hookrightarrow\Delta^p$ preserves normal families and collars (\lk{section*.1553}{Theorem\nobreakspace 13.9.1\null \nobreakspace\textup{{\textup  {(iv)}}\null }}, \lk{lemma.17.1.11}{Lemma\nobreakspace 17.1.11\null }), so $F\in\Norm_{n,0,p}$ on $D^n$ and $D_{k+1}$ is collared in $e_0^*(\phi^*E)_q\in\Norm_{n,0,0}$ on $D_{k+2}$.
Hence \lk{construction.17.2.1}{Construction\nobreakspace 17.2.1\null } and \lk{lemma.17.2.2}{Lemma\nobreakspace 17.2.2\null } yield $\operatorname{AtRep}_{\delta'}(e_0^*(\phi^*E)_q;D_{k+1})\in\Norm_{n,0,0}$ on $D_{k+2}$.
\end{proof}

\begin{definition}[Atomic cluster loci]
\label{def:emod-atomic-clusters}
Let $n\geq1$ and $a,k,p\geq0$, and let $(\mathbf B,E)\in(\sNest_{a,k+1})_p$.
Choose a chart $\phi\in(\Chart_{k+1}^{\mathrm{box}})_p$ lifting $\mathbf B$ and $\delta'\in(0,1/16)$ as in \lk{lemma.17.2.10}{Lemma\nobreakspace 17.2.10\null }, and for every $q\in\Delta^p$ set
\[
  \operatorname{AtRep}_q(\mathbf B,E)=\operatorname{AtRep}_{\delta'}\bigl(e_0^*(\phi^*E)_q;\,D_{k+1}\bigr)\in\Norm_{n,0,0}
\]
on $D_{k+2}$.
Let $\sNest^{\mathrm{atom}}_{a,k+1}\subseteq\sNest_{a,k+1}$ consist of the simplices $(\mathbf B,E)$ for which $\operatorname{AtRep}_q(\mathbf B,E)$ is an intrinsic normal cone (\lk{definition.14.7.12}{Definition\nobreakspace 14.7.12\null }) for every $q\in\Delta^p$.
Put $\sNest^{\mathrm{atom},I}_{a,k+1}=\sNest^{\mathrm{atom}}_{a,k+1}\cap\sNest^I_{a,k+1}$, viewed inside $(\arrCl{n}{a}{k}{1^n})^{(1)}$ through the isomorphism $\Theta$ of \lk{lemma.17.2.9}{Lemma\nobreakspace 17.2.9\null }.
\end{definition}

\begin{lemma}[Replaced cones are recognized outside the replaced box]
\label{lem:emod-replacement-incidence}
Let $n\geq1$, let $B\boxin B'$ be boxes in $\R^n$, let $\phi\colon D^n\xrightarrow{\cong}B$ be a coordinatewise increasing PL homeomorphism, and let $G\in\Norm_{n,0,0}$ on $B'$ and $\delta'\in(0,1/16)$ be such that $(G,\phi,\delta')$ satisfies the hypotheses of \lk{construction.17.2.1}{Construction\nobreakspace 17.2.1\null }.
Then $\operatorname{AtRep}_{\delta'}(G;\phi)$ is an intrinsic normal cone (\lk{definition.14.7.12}{Definition\nobreakspace 14.7.12\null }) if and only if $\overline T\cap\partial B\neq\varnothing$ for every stratum $T$ of $G|_{\operatorname{int}(B')\setminus B}$.
In this case, its vertex is $\phi(0)$.
\end{lemma}
\begin{proof}[prf:emod-replacement-incidence]
Put $R=\operatorname{AtRep}_{\delta'}(G;\phi)$, $U=\operatorname{int}(B')\setminus B$ and $o=\phi(0)$.
By \lk{lemma.17.2.2}{Lemma\nobreakspace 17.2.2\null }, $R$ is a normal family on $B'$ with $R|_U=G|_U$, the box $B$ is collared in $R$, and $R\|_B$ is the pushforward along $\phi$ of a product-collar radial atom.
Hence $R\|_B$ is an intrinsic normal cone with vertex $o$ (\lk{lemma.15.2.32}{Lemma\nobreakspace 15.2.32\null }, \lk{section*.1794}{Proposition\nobreakspace 14.7.21\null \nobreakspace\textup{{\textup  {(i)}}\null }}, \lk{lemma.14.7.18}{Lemma\nobreakspace 14.7.18\null }).
Let $S_o$ be the stratum of $R$ through $o$.
Then $\{o\}$ is a connected component of $S_o\cap\operatorname{int}(B)$, hence open in the connected manifold $S_o$ (\lk{section*.1296}{Proposition\nobreakspace 11.2.31\null \nobreakspace\textup{{\textup  {(i)}}\null }}), and $S_o=\{o\}$.
We use \lk{section*.1780}{Theorem\nobreakspace 14.7.19\null \nobreakspace\textup{{\textup  {(i)}}\null }} for the slicing trees without separators on $B$ and on $B'$.

Suppose that $R$ is an intrinsic normal cone.
Its unique spatial-interior $0$-stratum is $\{o\}$, so $o\in\overline S$ for every spatial-interior stratum $S$ of $R$.
Let $T$ be a stratum of $R|_U$, and let $S$ be the stratum of $R$ containing $T$.
Since $o\in\overline S$, there is a path in $S$ from a point of $T$ to a point of $\operatorname{int}(B)$.
This path stays in $T$ until it first meets $B$, and its first point in $B$ lies in $\overline T\cap\partial B$.

Conversely, suppose that the closure of every stratum of $R|_U$ meets $\partial B$, and let $S$ be a spatial-interior stratum of $R$.
We show that $S$ meets $\operatorname{int}(B)$.
If $S\not\subseteq\operatorname{int}(B)$, then $S$ meets $U$ or $\partial B$, so there exists $y\in\overline S\cap\partial B$.
Let $(J,\epsilon)$ be the face of $B$ whose relative interior contains $y$, and let $\eta$ be a two-sided collar width of $B$ in $R$.
The neighbourhood $W_{J,\eta}^\epsilon(B)$ of $y$ meets $S$, and $R$ is $J$-invariant on it (\lk{definition.17.1.6}{Definition\nobreakspace 17.1.6\null }), so $S$ contains a point of $W_{J,\eta}^\epsilon(B)\cap\operatorname{int}(B)$.
Every connected component of $S\cap\operatorname{int}(B)$ is a spatial-interior stratum of $R\|_B$, so its closure contains $o$.
Hence $o\in\overline S$ for every spatial-interior stratum $S$ of $R$, and $R$ is an intrinsic normal cone with vertex $o$.
\end{proof}

\begin{lemma}[The atomic cluster locus is a well-defined union of components]
\label{lem:emod-atomic-locus-well-defined}
Let $n\geq1$ and $a,k\geq0$.
The subset $\sNest^{\mathrm{atom}}_{a,k+1}\subseteq\sNest_{a,k+1}$ (\lk{definition.17.2.11}{Definition\nobreakspace 17.2.11\null }) does not depend on the choices of $\phi$ and $\delta'$, and is a union of connected components of $\sNest_{a,k+1}$ containing $\im(u_k)$ (\lk{lemma.17.1.45}{Lemma\nobreakspace 17.1.45\null }); in particular, $\sNest^{\mathrm{atom}}_{a,k+1}$ and $\sNest^{\mathrm{atom},I}_{a,k+1}$ are Kan complexes.
\end{lemma}
\begin{proof}[prf:emod-atomic-locus-well-defined]
Let $(\mathbf B,E)\in(\sNest_{a,k+1})_p$, and let $\phi$, $\delta'$ and $\operatorname{AtRep}_q(\mathbf B,E)$ be as in \lk{definition.17.2.11}{Definition\nobreakspace 17.2.11\null }.
For $q\in\Delta^p$, write $E_{(e_0,q)}$ for the fibre of $E$ over $(e_0,q)$.

\emph{Step~1: $\operatorname{AtRep}_q(\mathbf B,E)$ is an intrinsic normal cone if and only if $\overline T\cap\partial B_k(q)\neq\varnothing$ for every stratum $T$ of $E_{(e_0,q)}|_{\operatorname{int}(B_{k+1}(q))\setminus B_k(q)}$.}
The homeomorphism $\phi(-,q)$ carries $D_{k+1}$, $D_{k+2}$ and $e_0^*(\phi^*E)_q$ to $B_k(q)$, $B_{k+1}(q)$ and $E_{(e_0,q)}$ (\lk{section*.2075}{Construction\nobreakspace 17.1.15\null \nobreakspace\textup{{\textup  {(2)}}\null }}).
Hence the claim is \lk{lemma.17.2.12}{Lemma\nobreakspace 17.2.12\null } for the affine identification $D^n\cong D_{k+1}$ and $B'=D_{k+2}$ (\lk{lemma.17.2.10}{Lemma\nobreakspace 17.2.10\null }).
The condition on the strata $T$ involves neither $\phi$ nor $\delta'$, so $\sNest^{\mathrm{atom}}_{a,k+1}$ does not depend on these choices.

\emph{Step~2: $\sNest^{\mathrm{atom}}_{a,k+1}$ is a union of connected components.}
Let $v$ be a vertex of $\Delta^p$, let $q\in\Delta^p$ with $q\neq v$, and let $\gamma\colon\Delta^1\to\Delta^p$ be the affine map sending the two vertices to $v$ and $q$.
Put $G=e_0^*(\phi^*E)$, a normal family on $D_{k+2}$ in which $D_{k+1}$ is collared (\lk{section*.2079}{Lemma\nobreakspace 17.1.23\null \nobreakspace\textup{{\textup  {(i)}}\null }}).
Since $\gamma$ is injective, $\gamma^*G$ has the same properties (\lk{section*.1553}{Theorem\nobreakspace 13.9.1\null \nobreakspace\textup{{\textup  {(iv)}}\null }}, \lk{lemma.17.1.11}{Lemma\nobreakspace 17.1.11\null }).
The boundary profiles of its restriction to $D_{k+1}$ keep the common collar width $8\delta'$ (\lk{section*.1537}{Lemma\nobreakspace 13.8.10\null \nobreakspace\textup{{\textup  {(i)}}\null }}).
Hence $\operatorname{AtRep}_{\delta'}(\gamma^*G;D_{k+1})$ is defined (\lk{construction.17.2.1}{Construction\nobreakspace 17.2.1\null }), and it is an edge of $\Norm_{n,0}$ on $D_{k+2}$ from $\operatorname{AtRep}_v(\mathbf B,E)$ to $\operatorname{AtRep}_q(\mathbf B,E)$ (\lk{lemma.17.2.2}{Lemma\nobreakspace 17.2.2\null }).
By \lk{section*.1794}{Proposition\nobreakspace 14.7.21\null \nobreakspace\textup{{\textup  {(i)}}\null }}, its ends are both intrinsic normal cones or neither is.
By Step~1, the choices at $v$ may be restricted from $\Delta^p$, so a simplex of $\sNest_{a,k+1}$ lies in $\sNest^{\mathrm{atom}}_{a,k+1}$ if and only if one of its vertices does.

\emph{Step~3: $\im(u_k)\subseteq\sNest^{\mathrm{atom}}_{a,k+1}$.}
Let $(\mathbf B',E')\in(\sNest_{a,k})_p$ and $q\in\Delta^p$, and put $L=B'_k(q)$.
The two outer boxes of $u_k(\mathbf B',E')$ at $q$ are $L\boxin L^{+1}$, and on $\operatorname{int}(L^{+1})\setminus L$ its fibre over $(e_0,q)$ is the restriction of the fibre of $\operatorname{ext}(E')$ (\lk{construction.17.1.44}{Construction\nobreakspace 17.1.44\null }).
The partition $\operatorname{ext}(E')$ is clamp-invariant beyond $B'_k$ (\lk{section*.2092}{Lemma\nobreakspace 17.1.33\null \nobreakspace\textup{{\textup  {(i)}}\null }}, \lk{section*.2099}{Lemma\nobreakspace 17.1.37\null \nobreakspace\textup{{\textup  {(i)}}\null }}).
Let $x\in\operatorname{int}(L^{+1})\setminus L$, and put $y=\clamp_L(x)\in\partial L$.
Every point of $\{(1-t)x+ty:0\leq t<1\}$ lies in $\operatorname{int}(L^{+1})\setminus L$ and is clamped to $y$.
By clamp-invariance (\lk{definition.17.1.36}{Definition\nobreakspace 17.1.36\null }), this half-open segment lies in one stratum of the restricted fibre, and the closure of this stratum contains $y$.
Hence the condition of Step~1 holds for $u_k(\mathbf B',E')$ at every $q\in\Delta^p$.

\emph{Step~4: $\sNest^{\mathrm{atom}}_{a,k+1}$ and $\sNest^{\mathrm{atom},I}_{a,k+1}$ are Kan complexes.}
They are unions of connected components of $\sNest_{a,k+1}$ and $\sNest^I_{a,k+1}$ by Step~2, and these are Kan complexes (\lk{proposition.17.1.27}{Proposition\nobreakspace 17.1.27\null }).
\end{proof}

\begin{lemma}[Collared normal cones slice along the collared cube]
\label{lem:emod-collared-cone-slicing}
Let $n\geq1$ and $0<M<M'$, and let $S\in\Norm_{n,0,0}$ on $D_{M'}$ be an intrinsic normal cone with vertex $o\in\operatorname{int}(D_M)$ (\lk{definition.14.7.12}{Definition\nobreakspace 14.7.12\null }) such that $D_M$ is collared in $S$ (\lk{definition.17.1.6}{Definition\nobreakspace 17.1.6\null }).
Put $D^{(j)}=[-M',M']^j\times[-M,M]^{n-j}$ for $0\leq j\leq n$, and $C_{j,\pm}=[-M',M']^{j-1}\times(\pm[M,M'])\times[-M,M]^{n-j}$ for $1\leq j\leq n$.
Let $P_{\mathrm{col}}$ be the slicing partition of $D_{M'}$ obtained by cutting, for $j=n,n-1,\ldots,1$ in turn, $D^{(j)}$ along $x_j=-M$ and then along $x_j=M$ into $C_{j,-}$, $D^{(j-1)}$ and $C_{j,+}$.
Then $P_{\mathrm{col}}$ is transverse for $S$ (\lk{definition.14.7.5}{Definition\nobreakspace 14.7.5\null }), and for every $0\leq j\leq n$, $S\|_{D^{(j)}}$ (\lk{notation.14.3.4}{Notation\nobreakspace 14.3.4\null }) is an intrinsic normal cone with vertex $o$.
For every $1\leq j\leq n$ and both signs $\pm$, the closed cap $C_{j,\pm}$ satisfies
\[
  Z_{n-j}(S\|_{C_{j,\pm}})=\varnothing,
  \qquad
  Z_{n-j}^{\mathrm{rel}}\bigl(\operatorname{ext}(S)\bigr)\cap C_{j,\pm}=\varnothing
\]
(\lk{construction.17.1.12}{Construction\nobreakspace 17.1.12\null }, \lk{notation.14.7.4}{Notation\nobreakspace 14.7.4\null }).
\end{lemma}
\begin{proof}[prf:emod-collared-cone-slicing]
Put $\mathcal E=\operatorname{ext}(S)$, and for $z\in\R^n$ write $\mathcal E_z$ for the stratum of $\mathcal E$ through $z$.

\emph{Step~1: the closed skeleta of transverse nodes are traces of the skeleta of $\mathcal E$.}
We show that, for every node $Q$ of a transverse binary slicing tree for $S$ and every $0\leq d\leq n$,
\begin{equation}\label{eq:emod-collared-cone-slicing-skeleta}
  Z_d(S\|_Q)=\mathcal E^{\leq d}\cap Q=Z_d^{\mathrm{rel}}(\mathcal E)\cap Q.
\end{equation}
The unmarked continuation $S^{\mathrm{unm}}$ agrees with $\mathcal E$ near $D_{M'}$ (\lk{construction.14.3.7}{Construction\nobreakspace 14.3.7\null }, \lk{section*.2068}{Lemma\nobreakspace 17.1.13\null \nobreakspace\textup{{\textup  {(i)}}\null }}), so the first equality is \lk{section*.1768}{Lemma\nobreakspace 14.7.9\null \nobreakspace\textup{{\textup  {(iii)}}\null }}.
Since $\mathcal E$ is flagged-stratified (\lk{section*.2072}{Lemma\nobreakspace 17.1.14\null \nobreakspace\textup{{\textup  {(ii)}}\null }}), $\mathcal E^{\leq d}$ is closed (\lk{lemma.13.4.46}{Lemma\nobreakspace 13.4.46\null }), and the second equality follows.

\emph{Step~2: for every $z\in\partial D_M$ with active set $J=\{i:\abs{z_i}=M\}$, $\dim\mathcal E_z\geq n-\min J+1$.}
Put $\epsilon_i=\operatorname{sgn}(z_i)$ for $i\in J$, and let $\eta$ be a two-sided collar width of $D_M$ in $S$.
By \lk{lemma.17.1.10}{Lemma\nobreakspace 17.1.10\null }, $F=S\|_{D_M}$ is a normal family on $D_M$, and near $z$ the partitions $\mathcal E$ and $S$ coincide and equal the product of the interior of the collar profile $F_J^\epsilon$ with $(-\eta,\eta)^J$.
This profile has dimension threshold $r_J=n-\min J+1-\abs{J}$ (\lk{section*.1542}{Proposition\nobreakspace 13.8.13\null \nobreakspace\textup{{\textup  {(ii)}}\null }}, \lk{notation.13.6.5}{Notation\nobreakspace 13.6.5\null }).
Hence $\dim\mathcal E_z\geq r_J+\abs{J}=n-\min J+1$.

\emph{Step~3: downward induction on $j$.}
We show that the cuts leading to $D^{(j)}$ are transverse and that $S\|_{D^{(j)}}$ is an intrinsic normal cone with vertex $o$.
For $j=n$, this is the hypothesis on $S$.
Assume the claim for some $1\leq j\leq n$, and put $U_j=(-M,M)^j\times[-M,M]^{n-j}$.
By \lk{section*.1780}{Theorem\nobreakspace 14.7.19\null \nobreakspace\textup{{\textup  {(i)}}\null }}, $Z_{n-j}(S\|_{D^{(j)}})$ is connected and contains $o\in U_j$.
The frontier of $U_j$ in $D^{(j)}$ consists of the points $z\in\partial D_M$ with $\min J\leq j$, for which $\dim\mathcal E_z\geq n-j+1$ by Step~2.
By \lk{equation.17.2}{Equation\nobreakspace 17.2\null }, no such point lies in $Z_{n-j}(S\|_{D^{(j)}})$, so $Z_{n-j}(S\|_{D^{(j)}})\subseteq U_j$.
Since $\abs{x_j}\geq M$ on $C_{j,\pm}\subseteq D^{(j)}$, \lk{equation.17.2}{Equation\nobreakspace 17.2\null } gives
\[
  Z_{n-j}^{\mathrm{rel}}(\mathcal E)\cap C_{j,\pm}=Z_{n-j}(S\|_{D^{(j)}})\cap C_{j,\pm}=\varnothing.
\]
The separators $x_j=-M$ and $x_j=M$ lie in $C_{j,-}$ and $C_{j,+}$, and the parents of both cuts and the two caps are contained in $D^{(j)}$.
By \lk{lemma.14.7.6}{Lemma\nobreakspace 14.7.6\null }, both cuts are therefore transverse, and $Z_{n-j}(S\|_{C_{j,\pm}})=\varnothing$.
Since $\abs{o_j}<M$, the point $o$ lies on the inner side of both cuts.
By \lk{lemma.14.8.3}{Lemma\nobreakspace 14.8.3\null }, the restriction of $S$ to the inner child of each cut is isomorphic to its restriction to the parent by a face-preserving stratified PL isomorphism, hence is an intrinsic normal cone (\lk{lemma.14.7.18}{Lemma\nobreakspace 14.7.18\null }), and its vertex is the interior $0$-stratum $\{o\}$.
The inner child of the second cut is $D^{(j-1)}$, which completes the induction.
\end{proof}

\begin{lemma}[Pullbacks along trailing deformations of a box are normal]
\label{lem:emod-trailing-box-pullback}
Let $n\geq1$, $a,p\geq0$, and $M,\rho>0$, and let $E'\in\Norm_{n,a}(\Delta^p)$ be a normal family on $D_M$ (\lk{notation.17.1.2}{Notation\nobreakspace 17.1.2\null }, \lk{definition.17.1.5}{Definition\nobreakspace 17.1.5\null }).
Put $\Omega=(-M-\rho,M+\rho)^n\times\DSt{a}\times\Delta^p\times[0,1]_s$, and let $\Psi\colon\Omega\to\R^n\times\DSt{a}\times\Delta^p$, $\Psi(x,t,q,s)=(g(x,q,s),t,q)$, be a PL map.
Assume that at every $(x_0,t_0,q_0,s_0)\in\Omega$, letting $d$ be the relative spatial dimension of the stratum of $\operatorname{ext}(E')$ (\lk{construction.17.1.12}{Construction\nobreakspace 17.1.12\null }) at $(g(x_0,q_0,s_0),t_0,q_0)$, the map $g$ satisfies:
\begin{enumerate}[label=\textup{(\arabic*)}]
  \item\ilb{item:emod-trailing-box-pullback-local-triangularity-pullbacks}
    $g$ fixes $x_{\leq n-d}$ locally and acts on $\last_d x$ as a PL function of $(\last_d x,q,s)$;
  \item\ilb{item:emod-trailing-box-pullback-boundary-constraints-occur-coordinates}
    every $1\leq i\leq n$ with $\abs{x_{0,i}}=M$ satisfies $i\geq n-d+1$.
\end{enumerate}
Then the partition $\mathcal H=(\Psi^*\operatorname{ext}(E'))\|_{D_M}$ of $D_M\times\DSt{a}\times\Delta^p\times[0,1]_s$ belongs to $\PLStrat$ and satisfies interior open-skeleton submersion.
The restriction of $\mathcal H$ to a face $(K,\epsilon)$ of $D_M$ belongs to $\PLStrat$ and satisfies interior open-skeleton submersion of threshold $r_K$ (\lk{notation.13.6.5}{Notation\nobreakspace 13.6.5\null }) if $\abs{K}<n$, and is the row partition if $\abs{K}=n$.
If moreover $\mathcal H$ admits uniform facet collars (\lk{definition.13.8.6}{Definition\nobreakspace 13.8.6\null }), then $\mathcal H\in\Norm_{n,a}(\Delta^p\times[0,1]_s)$.
\end{lemma}
\begin{proof}[prf:emod-trailing-box-pullback]
By \lk{section*.2072}{Lemma\nobreakspace 17.1.14\null \nobreakspace\textup{{\textup  {(ii)}}\null }} and \lk{section*.1466}{Lemma\nobreakspace 13.4.45\null \nobreakspace\textup{{\textup  {(i)}}\null }}, $\operatorname{ext}(E')$ is a coordinate-flag row germ on $\R^n\times\DSt{a}\times\Delta^p$.
Let $K\subseteq\{1,\ldots,n\}$ and $\epsilon\in\{-,+\}^K$, where $K=\varnothing$ stands for $D_M$ itself, and put $n'=n-\abs{K}$.
Let $\Psi_K(y,t,q,s)=\Psi(\iota_K^\epsilon(y),t,q,s)$ be the face-restricted map, where $\iota_K^\epsilon$ inserts $x_K=\epsilon_K M$.

Suppose first that $n'=0$.
Condition~\lk{section*.2132}{\textup{{\textup  {(2)}}\null }} for $i=1$ gives $d=n$ at every point, so the preimages under $\Psi_K$ of the strata of $\operatorname{ext}(E')$ are open in each row (\lk{section*.1471}{Proposition\nobreakspace 13.4.48\null \nobreakspace\textup{{\textup  {(i)}}\null }}).
Since the rows are connected, the restriction is the row partition.

Suppose now that $n'\geq1$.
At each point of the domain of $\Psi_K$, condition~\lk{section*.2132}{\textup{{\textup  {(2)}}\null }} puts $K$ among the last $d$ coordinates.
Thus the insertion of $x_K=\epsilon_K M$ preserves the leading $n-d$ coordinates, and by~\lk{section*.2131}{\textup{{\textup  {(1)}}\null }} the remaining outputs of $g$ depend only on the last $d-\abs{K}$ coordinates of $y$ and $(q,s)$.
Since $\Psi_K$ preserves $t$, it is trailing for $\operatorname{ext}(E')$ at that point (\lk{section*.1479}{Lemma\nobreakspace 13.5.6\null \nobreakspace\textup{{\textup  {(i)}}\null }}).
Hence $\Psi_K^*\operatorname{ext}(E')$ is flagged-stratified, and its stratum at that point has relative spatial dimension $d-\abs{K}$ (\lk{section*.1488}{Lemma\nobreakspace 13.5.9\null \nobreakspace\textup{{\textup  {(i)}}\null }}, \lk{section*.1489}{Lemma\nobreakspace 13.5.9\null \nobreakspace\textup{{\textup  {(ii)}}\null }}).
For $K\neq\varnothing$, the bound $d\geq n-\min K+1$ gives $d-\abs{K}\geq r_K$.
At every point of $D'_K=[-M,M]^{n'}$, condition~\lk{section*.2132}{\textup{{\textup  {(2)}}\null }} places the active indices of $D'_K$ among the last $d-\abs{K}$ coordinates of $\R^{n'}$.
By \lk{lemma.13.5.10}{Lemma\nobreakspace 13.5.10\null } and \lk{section*.1381}{Lemma\nobreakspace 13.3.3\null \nobreakspace\textup{{\textup  {(i)}}\null }}, the restriction of $\mathcal H$ to the face therefore belongs to $\PLStrat$ and agrees with $\Psi_K^*\operatorname{ext}(E')$ over $\operatorname{int}(D'_K)$, where it satisfies open-skeleton submersion of threshold $r_K$ (\lk{proposition.13.4.48}{Proposition\nobreakspace 13.4.48\null }).

If $\mathcal H$ admits uniform facet collars, then $\mathcal H\in\Norm_{n,a}(\Delta^p\times[0,1]_s)$ by \lk{definition.13.8.7}{Definition\nobreakspace 13.8.7\null }.
\end{proof}

\begin{lemma}[Caps retract onto the inner cube by descending clamping]
\label{lem:emod-cap-retraction}
Let $n\geq1$ and $a,k,p\geq0$, let $\sNest^{\mathrm{fix,atom}}_{a,k+1}\subseteq\sNest^{\mathrm{fix}}_{a,k+1}$ be the preimage of $\sNest^{\mathrm{atom}}_{a,k+1}$ (\lk{definition.17.2.11}{Definition\nobreakspace 17.2.11\null }), and let $u_k^{\mathrm{fix}}\colon\sNest^{\mathrm{fix}}_{a,k}\to\sNest^{\mathrm{fix,atom}}_{a,k+1}$ be $u_k^{\mathrm{fix}}(F)=\operatorname{ext}(F)\|_{D_{k+2}}$.
For $1\leq j\leq n$, put $C_{j,\pm}=[-(k+2),k+2]^{j-1}\times(\pm[k+1,k+2])\times[-(k+1),k+1]^{n-j}$.
Let $E^{(1)}\in(\sNest^{\mathrm{fix,atom}}_{a,k+1})_p$ satisfy $\partial E^{(1)}\subseteq\im(u_k^{\mathrm{fix}})$ and, for every $1\leq j\leq n$ and both signs $\pm$,
\[
  (C_{j,\pm}\times\DSt{a}\times\Delta^p)\cap Z_{n-j}^{\mathrm{rel}}\bigl(\operatorname{ext}(E^{(1)})\bigr)=\varnothing.
\]
Then there is a PL homotopy in $\sNest^{\mathrm{fix,atom}}_{a,k+1}$, constant over $\partial\Delta^p$, from $E^{(1)}$ to $u_k^{\mathrm{fix}}(E^{(1)}\|_{D_{k+1}})$.
\end{lemma}
\begin{proof}[prf:emod-cap-retraction]
Put $E=E^{(1)}$ and $V=\operatorname{ext}(E)$, and let $\delta\in(0,\tfrac12)$ be a collar width of $E$ on $D_{k+2}$.
Then $V$ is a compact pasting family with end radius $k+2-\delta$, and $V\|_{D_{k+2}}=E$ (\lk{section*.2072}{Lemma\nobreakspace 17.1.14\null \nobreakspace\textup{{\textup  {(ii)}}\null }}, \lk{section*.2068}{Lemma\nobreakspace 17.1.13\null \nobreakspace\textup{{\textup  {(i)}}\null }}).
For $s\in[0,1]$, let $g_s\colon\R^n\to\R^n$ be the map with coordinates
\[
  g_s(x)_i=\clamp_{[-h_i(s),\,h_i(s)]}(x_i),
  \qquad
  h_i(s)=k+2-\clamp_{[0,1]}(ns-n+i)
  \qquad(1\leq i\leq n)
\]
(\lk{notation.17.1.2}{Notation\nobreakspace 17.1.2\null }).
As $s$ grows, these maps clamp the coordinates $x_n,\ldots,x_1$ one after the other: if $h_i(s)<k+2$, then $h_\ell(s)=k+1$ for every $\ell>i$.
Moreover, $g_0=\clamp_{D_{k+2}}$, $g_1=\clamp_{D_{k+1}}$, and every $g_s$ fixes $D_{k+1}$ pointwise.
Consider the PL map
\[
  \Psi\colon(-k-3,k+3)^n\times\DSt{a}\times\Delta^p\times[0,1]\longrightarrow\R^n\times\DSt{a}\times\Delta^p,
  \qquad
  \Psi(x,t,q,s)=(g_s(x),t,q),
\]
and put $\mathcal H=(\Psi^*V)\|_{D_{k+2}}$.
We show that $\mathcal H$ is the required homotopy.

\emph{Step~1: $\Psi$ satisfies the hypotheses of \lk{lemma.17.2.15}{Lemma\nobreakspace 17.2.15\null } with $M=k+2$ and $\rho=1$.}
Let $(x,t,q,s)$ be a point of the domain, put $y=g_s(x)$, and let $d$ be the relative spatial dimension of the stratum of $V$ through $(y,t,q)$.
We claim that $i\geq n-d+1$ for every $i$ with $\abs{x_i}\geq h_i(s)$.
For such $i$, we have $\abs{y_i}=h_i(s)$.
\begin{enumerate}[label=\textup{(\arabic*)}]
  \item If $h_i(s)=k+2$, then $\abs{y_i}$ exceeds the end radius of $V$, and $d\geq n-i+1$ (\lk{section*.1514}{Lemma\nobreakspace 13.6.10\null \nobreakspace\textup{{\textup  {(i)}}\null }}).
  \item If $h_i(s)<k+2$, then $\abs{y_i}\geq k+1$ and $\abs{y_\ell}\leq k+1$ for every $\ell>i$, so $y\in C_{i,+}\cup C_{i,-}$, and the hypothesis on the caps gives $d\geq n-i+1$.
\end{enumerate}
Hence $\abs{x_i}<h_i(s)$ for every $i\leq n-d$, so $g$ fixes these coordinates near $(x,s)$.
Every other output $g_s(x)_i$ depends only on $(x_i,s)$, which proves~\lk{section*.2131}{Lemma\nobreakspace 17.2.15\null \nobreakspace\textup{{\textup  {(1)}}\null }}.
If $\abs{x_i}=k+2$, then $\abs{x_i}\geq h_i(s)$, and the claim gives~\lk{section*.2132}{Lemma\nobreakspace 17.2.15\null \nobreakspace\textup{{\textup  {(2)}}\null }}.

\emph{Step~2: $\mathcal H\in\Norm_{n,a}(\Delta^p\times[0,1])$ on $D_{k+2}$.}
By Step~1 and \lk{lemma.17.2.15}{Lemma\nobreakspace 17.2.15\null }, it suffices to find uniform facet collars.
Let $1\leq i\leq n$ and $\epsilon\in\{-,+\}$, and let $x_i=\epsilon(k+2-w)$ with $0\leq w<\delta/2$.
Then $\epsilon g_s(x)_i=\min\{k+2-w,h_i(s)\}$, and the other coordinates of $g_s(x)$ do not depend on $w$.
If $h_i(s)\leq k+2-\delta/2$, then $g_s(x)$ is constant in $w$.
Otherwise $\epsilon g_s(x)_i>k+2-\delta/2$, where $V$ is invariant under translation in $x_i$.
In both cases $\Psi(x,t,q,s)$ stays in one stratum of $V$ as $w$ varies.
Hence $\mathcal H$ has collar width $\delta/2$ on $D_{k+2}$ (\lk{definition.17.1.5}{Definition\nobreakspace 17.1.5\null }).

\emph{Step~3: $D_1,\ldots,D_{k+1}$ are collared in $\mathcal H$.}
Let $1\leq r\leq k+1$, let $\eta_r\in(0,\tfrac12)$ be a two-sided collar width of $D_r$ in $E$, let $(J,\mu)\in\cF_n$, and put $W=W_{J,\eta_r}^\mu(D_r)$.
If $r\leq k$, then $W\subseteq D_{k+1}$ and $g_s$ fixes $W$ pointwise.
If $r=k+1$, then on $W$ the map $g_s$ fixes the coordinates outside $J$, and for $j\in J$ it maps the interval $\abs{x_j-\mu_j(k+1)}<\eta_r$ into itself, because $h_j(s)\geq k+1$.
Thus $g_s$ maps every segment in $W$ in a direction $x_j$ with $j\in J$ onto a segment in this direction or a point of $W$, and over each $(t,q)$ its image lies in one stratum of $V$.
Hence the segment itself lies in one stratum of $\mathcal H$, and $D_r$ is collared in $\mathcal H$ (\lk{section*.2057}{Lemma\nobreakspace 17.1.7\null \nobreakspace\textup{{\textup  {(i)}}\null }}).
By Step~2, the restrictions of $\mathcal H$ to the simplices of the prism triangulation of $\Delta^p\times[0,1]$ form a homotopy in $\sNest^{\mathrm{fix}}_{a,k+1}$ (\lk{section*.1553}{Theorem\nobreakspace 13.9.1\null \nobreakspace\textup{{\textup  {(iv)}}\null }}, \lk{lemma.17.1.11}{Lemma\nobreakspace 17.1.11\null }).

\emph{Step~4: $\mathcal H|_{s=0}=E$ and $\mathcal H|_{s=1}=u_k^{\mathrm{fix}}(E\|_{D_{k+1}})$.}
The first equality holds since $g_0$ fixes $D_{k+2}$ pointwise.
Put $F=E\|_{D_{k+1}}$ and $U=\operatorname{ext}(F)$, let $\eta\in(0,\tfrac12)$ be both a two-sided collar width of $D_{k+1}$ in $E$ and a collar width of $F$, and put $c=\clamp_{D_{k+1-\eta/2}}$.
Writing $g_1$ and $c$ also for their products with $\id_{\DSt{a}\times\Delta^p}$, we show that
\[
  g_1^*V=c^*V=c^*U=U.
\]
For $x\in\R^n$, let $J$ be the set of indices $i$ with $\abs{g_1(x)_i}>k+1-\eta/2$.
The points $g_1(x)$ and $c(x)$ differ only in the coordinates in $J$, and if $J\neq\varnothing$, both lie in the collar of width $\eta$ of one face $(J,\mu)$ of $D_{k+1}$.
Since $D_{k+1}$ is collared in $E$, they lie in one stratum of $V$ over each $(t,q)$, which proves the first equality.
The second holds because $c$ maps into $\operatorname{int}(D_{k+1})$, where $V$ and $U$ both restrict to $F^\circ$ (\lk{section*.2068}{Lemma\nobreakspace 17.1.13\null \nobreakspace\textup{{\textup  {(i)}}\null }}).
The family $U$ has end radius $k+1-\eta$ (\lk{section*.2072}{Lemma\nobreakspace 17.1.14\null \nobreakspace\textup{{\textup  {(ii)}}\null }}), and $c$ moves each coordinate that it changes within one end beyond this radius.
Hence $x$ and $c(x)$ lie in one stratum of $U$ over each $(t,q)$, which proves the third equality.
Restriction to $D_{k+2}$ gives $\mathcal H|_{s=1}=U\|_{D_{k+2}}=u_k^{\mathrm{fix}}(F)$.

\emph{Step~5: $\mathcal H$ is constant over $\partial\Delta^p$ and lies in $\sNest^{\mathrm{fix,atom}}_{a,k+1}$.}
Let $Q$ be a facet of $\Delta^p$.
By hypothesis, $E|_Q=u_k^{\mathrm{fix}}(F_Q)$ for some $F_Q$ in $\sNest^{\mathrm{fix}}_{a,k}$, so $V|_Q=\operatorname{ext}(E|_Q)=\operatorname{ext}(F_Q)$ (\lk{lemma.17.1.40}{Lemma\nobreakspace 17.1.40\null }, \lk{section*.2104}{Lemma\nobreakspace 17.1.39\null \nobreakspace\textup{{\textup  {(ii)}}\null }}).
This partition is clamp-invariant beyond $D_{k+1}$ (\lk{section*.2103}{Lemma\nobreakspace 17.1.39\null \nobreakspace\textup{{\textup  {(i)}}\null }}).
Since $\clamp_{D_{k+1}}\circ g_s=\clamp_{D_{k+1}}$, the points $(g_s(x),t,q)$ and $(x,t,q)$ lie in one stratum of $V$ for every $q\in Q$.
Hence $\mathcal H$ is constant over $\partial\Delta^p$.
The homotopy $\mathcal H$ starts at $E\in\sNest^{\mathrm{fix,atom}}_{a,k+1}$, and $\sNest^{\mathrm{fix,atom}}_{a,k+1}$ is the preimage of a union of connected components (\lk{lemma.17.2.13}{Lemma\nobreakspace 17.2.13\null }), so $\mathcal H$ stays in it.
\end{proof}

\begin{lemma}[Outer collar inflation is an equivalence onto atomic clusters]
\label{lem:emod-atomic-cluster-equivalence}
Let $n\geq1$ and $a,k\geq0$.
Outer collar inflation and inclusion (\lk{lemma.17.1.45}{Lemma\nobreakspace 17.1.45\null }, \lk{definition.17.2.11}{Definition\nobreakspace 17.2.11\null }) induce weak equivalences of Kan complexes
\[
  \sNest_{a,k}
  \xrightarrow[\;\simeq\;]{\;u_k\;}
  \sNest^{\mathrm{atom}}_{a,k+1}
  \xleftarrow[\;\simeq\;]{\;\mathrm{incl}\;}
  \sNest^{\mathrm{atom},I}_{a,k+1}.
\]
\end{lemma}
\begin{proof}[prf:emod-atomic-cluster-equivalence]
By \lk{lemma.17.2.13}{Lemma\nobreakspace 17.2.13\null }, $\sNest^{\mathrm{atom}}_{a,k+1}\subseteq\sNest_{a,k+1}$ is a union of connected components containing $\im(u_k)$, and all three complexes are Kan (\lk{proposition.17.1.27}{Proposition\nobreakspace 17.1.27\null }).

\emph{Step~1: $\sNest^{\mathrm{atom},I}_{a,k+1}\to\sNest^{\mathrm{atom}}_{a,k+1}$ is a weak equivalence.}
The inclusion $\sNest^I_{a,k+1}\to\sNest_{a,k+1}$ is a weak equivalence (\lk{proposition.17.1.27}{Proposition\nobreakspace 17.1.27\null }).
Its restriction to the union of components $\sNest^{\mathrm{atom}}_{a,k+1}$ is $\sNest^{\mathrm{atom},I}_{a,k+1}\to\sNest^{\mathrm{atom}}_{a,k+1}$.

\emph{Step~2: it suffices that $u_k^{\mathrm{fix}}$ is a weak equivalence.}
Keep $\sNest^{\mathrm{fix,atom}}_{a,k+1}$ and $u_k^{\mathrm{fix}}\colon\sNest^{\mathrm{fix}}_{a,k}\to\sNest^{\mathrm{fix,atom}}_{a,k+1}$ from \lk{lemma.17.2.16}{Lemma\nobreakspace 17.2.16\null }.
Restricting $\operatorname{ext}_1(\phi)$ (\lk{construction.17.1.18}{Construction\nobreakspace 17.1.18\null }) to $D_{k+2}\times\Delta^p$ defines $\operatorname{ext}_1\colon\Chart_k^{\mathrm{box}}\to\Chart_{k+1}^{\mathrm{box}}$ fitting into the commutative square
\[
  \dg{172}{247.13055pt}{31.84462pt}{29.60995pt}
\]
whose vertical maps are the chart-pullback weak equivalences of \lk{proposition.17.1.27}{Proposition\nobreakspace 17.1.27\null }.
By \lk{lemma.17.1.26}{Lemma\nobreakspace 17.1.26\null } and two-out-of-three, it suffices to prove that $u_k^{\mathrm{fix}}$ is a weak equivalence.
Restriction to $D_{k+1}$ is a left inverse of $u_k^{\mathrm{fix}}$, so its image identifies with the Kan complex $\sNest^{\mathrm{fix}}_{a,k}$, and $\sNest^{\mathrm{fix,atom}}_{a,k+1}$ is a union of components of the Kan complex $\sNest^{\mathrm{fix}}_{a,k+1}$ (\lk{lemma.17.1.25}{Lemma\nobreakspace 17.1.25\null }).
By the Kan case of \lk{lemma.14.1.4}{Lemma\nobreakspace 14.1.4\null }, it suffices, for every $p\geq0$ and every $E\in(\sNest^{\mathrm{fix,atom}}_{a,k+1})_p$ with $\partial E\subseteq\im(u_k^{\mathrm{fix}})$, to deform $E$ into $\im(u_k^{\mathrm{fix}})$ while keeping its boundary in that image; fix such $p$ and $E$.

\emph{Step~3: the avoidance identity holds over $\{e_0\}\times\Delta^p$.}
Keep the closed caps $C_{j,\pm}$ ($1\leq j\leq n$) of \lk{lemma.17.2.16}{Lemma\nobreakspace 17.2.16\null }.
Fix $q\in\Delta^p$, $1\leq j\leq n$, and a sign $\pm$.
The family $S_q=\operatorname{AtRep}_{\delta'}(e_0^*E_q;D_{k+1})$ is an intrinsic normal cone on $D_{k+2}$ with vertex $0\in\operatorname{int}(D_{k+1})$, and $D_{k+1}$ is collared in it (\lk{definition.17.2.11}{Definition\nobreakspace 17.2.11\null }, \lk{lemma.17.2.12}{Lemma\nobreakspace 17.2.12\null }, \lk{lemma.17.2.2}{Lemma\nobreakspace 17.2.2\null }).
Hence \lk{lemma.17.2.14}{Lemma\nobreakspace 17.2.14\null } with $M=k+1$ and $M'=k+2$ gives $Z_{n-j}^{\mathrm{rel}}(\operatorname{ext}(S_q))\cap C_{j,\pm}=\varnothing$.
By \lk{lemma.17.2.2}{Lemma\nobreakspace 17.2.2\null }, $S_q$ agrees with $e_0^*E_q$ on an open neighbourhood of $D_{k+2}\setminus\operatorname{int}(D_{k+1})$.
Both outward continuations can be formed with one sufficiently small collar width (\lk{section*.2068}{Lemma\nobreakspace 17.1.13\null \nobreakspace\textup{{\textup  {(i)}}\null }}), so $\operatorname{ext}(S_q)$ agrees with $\operatorname{ext}(e_0^*E_q)$ on an open neighbourhood of $\R^n\setminus\operatorname{int}(D_{k+1})\supseteq C_{j,\pm}$.
Hence $Z_{n-j}^{\mathrm{rel}}(\operatorname{ext}(e_0^*E_q))\cap C_{j,\pm}=\varnothing$.
The fibre of $\operatorname{ext}(e_0^*E)$ over $q$ is $\operatorname{ext}(e_0^*E_q)$ (\lk{section*.1384}{Lemma\nobreakspace 13.3.3\null \nobreakspace\textup{{\textup  {(iv)}}\null }}), and restricting a row chart to $q$ preserves its spatial dimension (\lk{corollary.13.4.44}{Corollary\nobreakspace 13.4.44\null }, \lk{lemma.11.2.45}{Lemma\nobreakspace 11.2.45\null }).
Hence, for every $1\leq j\leq n$ and both signs $\pm$,
\[
  (C_{j,\pm}\times\Delta^p)\cap Z_{n-j}^{\mathrm{rel}}\bigl(\operatorname{ext}(e_0^*E)\bigr)=\varnothing.
\]

\emph{Step~4: after coordinatewise rescaling, the avoidance identity holds over $\DSt{a}\times\Delta^p$, and \lk{lemma.17.2.16}{Lemma\nobreakspace 17.2.16\null } concludes.}
By frontier dimension monotonicity (\lk{section*.1401}{Lemma\nobreakspace 13.4.10\null \nobreakspace\textup{{\textup  {(i)}}\null }}, applicable to flagged-stratified families by \lk{lemma.13.4.45}{Lemma\nobreakspace 13.4.45\null }, \lk{lemma.13.4.13}{Lemma\nobreakspace 13.4.13\null } and \lk{section*.1407}{Lemma\nobreakspace 13.4.12\null \nobreakspace\textup{{\textup  {(i)}}\null }}) and local finiteness (\lk{section*.1297}{Proposition\nobreakspace 11.2.31\null \nobreakspace\textup{{\textup  {(ii)}}\null }}), for every $1\leq j\leq n$ and both signs $\pm$, the set $Z_{n-j}^{\mathrm{rel}}(\operatorname{ext}(E))$ is closed in $\R^n\times\DSt{a}\times\Delta^p$ and meets $\{t=e_0\}$ inside $Z_{n-j}^{\mathrm{rel}}(\operatorname{ext}(e_0^*E))\times\{e_0\}$, hence is disjoint from the compact set $C_{j,\pm}\times\{e_0\}\times\Delta^p$ by Step~3.
When $a=0$, set $E^{(1)}=E$; then $\DSt{0}=\{e_0\}$, so Step~3 already gives the avoidance identity over $\DSt{0}\times\Delta^p$.
Assume now that $a\geq1$.
Compactness yields $\varepsilon>0$ such that, for every $1\leq j\leq n$ and both signs $\pm$, $(C_{j,\pm}\times\{T_1\leq\varepsilon\}\times\Delta^p)\cap Z_{n-j}^{\mathrm{rel}}(\operatorname{ext}(E))=\varnothing$.
Choose scale constants $1=\lambda_0>\lambda_1>\cdots>\lambda_a>0$ with $\lambda_1\leq\varepsilon$, and pull $E$ back along the coordinatewise rescaling homotopy $b_\lambda\colon\DSt{a}\times[0,1]\to\DSt{a}$ (\lk{construction.13.5.14}{Construction\nobreakspace 13.5.14\null }, \lk{section*.1495}{Lemma\nobreakspace 13.5.15\null \nobreakspace\textup{{\textup  {(i)}}\null }}, \lk{section*.1553}{Theorem\nobreakspace 13.9.1\null \nobreakspace\textup{{\textup  {(iv)}}\null }}).
Because $\id_{\R^n}\times b_\lambda\times\id_{\Delta^p}$ fixes the spatial coordinates and sends every collar segment in $W_{J,\eta}^\epsilon(D_r)\times\{(t,q,s)\}$ into a single stratum of $E$, it preserves the collars of $D_1,\ldots,D_{k+1}$ (\lk{section*.2057}{Lemma\nobreakspace 17.1.7\null \nobreakspace\textup{{\textup  {(i)}}\null }}).
Because $b_\lambda$ fixes $e_0$ and $\sNest^{\mathrm{fix,atom}}_{a,k+1}$ is defined at $e_0$, the homotopy stays in $\sNest^{\mathrm{fix,atom}}_{a,k+1}$.
Because $u_k^{\mathrm{fix}}$ commutes with base change along $b_\lambda$ (\lk{construction.17.1.12}{Construction\nobreakspace 17.1.12\null }, \lk{section*.1384}{Lemma\nobreakspace 13.3.3\null \nobreakspace\textup{{\textup  {(iv)}}\null }}), the homotopy keeps $\partial\Delta^p$ in $\im(u_k^{\mathrm{fix}})$.
It ends at $E^{(1)}=e_\lambda^*E$, where every $t\in\DSt{a}$ satisfies $T_1(e_\lambda(t))\leq\lambda_1\leq\varepsilon$.
Since $\operatorname{ext}(E^{(1)})=(\id_{\R^n}\times e_\lambda\times\id_{\Delta^p})^*\operatorname{ext}(E)$ (\lk{section*.1384}{Lemma\nobreakspace 13.3.3\null \nobreakspace\textup{{\textup  {(iv)}}\null }}) and row-chart substitution preserves relative spatial dimensions (\lk{lemma.11.2.45}{Lemma\nobreakspace 11.2.45\null }), we obtain $(C_{j,\pm}\times\DSt{a}\times\Delta^p)\cap Z_{n-j}^{\mathrm{rel}}(\operatorname{ext}(E^{(1)}))=\varnothing$ for every $1\leq j\leq n$ and both signs $\pm$.
Applying \lk{lemma.17.2.16}{Lemma\nobreakspace 17.2.16\null } to $E^{(1)}$ finishes the deformation into $\im(u_k^{\mathrm{fix}})$, proving that $u_k^{\mathrm{fix}}$, and hence $u_k$, is a weak equivalence.
\end{proof}

Let $\ArrCl{n}{a}{k,\mathrm{adm}}\subseteq\ArrCl{n}{a}{k}$ be the subcomplex of cluster-admissible arrays (\lk{definition.17.2.22}{Definition\nobreakspace 17.2.22\null }).
At every parameter, the replaced family of such an array has a transverse slicing partition whose separators avoid the cluster boxes.
Each leaf is either vertex-free without a cluster box, or an intrinsic normal cone with at most one cluster box.
The proof of \lk{theorem.17.2.41}{Theorem\nobreakspace 17.2.41\null } applies \lk{proposition.14.9.10}{Proposition\nobreakspace 14.9.10\null } to them, and \lk{lemma.17.2.33}{Lemma\nobreakspace 17.2.33\null } shows that the inclusion is a weak equivalence by shrinking each cluster with the positive-mass radial shrinkings of \lk{construction.17.2.18}{Construction\nobreakspace 17.2.18\null }.

\begin{construction}[Positive-mass radial shrinkings]
\label{con:emod-positive-mass-cone}
Let $n\geq1$ and $k,p\geq0$, and let $K$ be a parameter polytope with coordinate $u\in K$ (\lk{definition.11.2.39}{Definition\nobreakspace 11.2.39\null }); we use \lk{convention.15.1.1}{Convention\nobreakspace 15.1.1\null } and \lk{notation.11.1.32}{Notation\nobreakspace 11.1.32\null }.
Let $E\in\Rad_{n,k,p}$ (\lk{definition.15.1.8}{Definition\nobreakspace 15.1.8\null }) have radial collar radius $r_E$, let $\varepsilon\in(0,1)$, and let $\lambda\colon K\to[\varepsilon,1]$ be a PL map.
The \emph{positive-mass radial shrinking} $E^{[\lambda]}$ is the partition of $D^n\times\DSt{k}\times\Delta^p\times K$ given by two prescriptions:
\begin{enumerate}[label=\textup{(\arabic*)}]
  \item\ilb{item:emod-positive-mass-cone-interior}
    on $\{r<\lambda(u)\}$, its pieces are the rowwise connected components of the preimages of the strata of $E$ under $(x,T,q,u)\mapsto(x/\lambda(u),\Trunc_{\lambda(u)}(T)/\lambda(u),\samp_{\lambda(u)}(q))$ (\lk{section*.1262}{Lemma\nobreakspace 11.1.33\null \nobreakspace\textup{{\textup  {(v)}}\null }}, restricting to $\delta_{\lambda(u)}$ of \lk{notation.15.3.1}{Notation\nobreakspace 15.3.1\null } where $T_1\leq\lambda(u)$);
  \item\ilb{item:emod-positive-mass-cone-radial-collar}
    on $\{\lambda(u)r_E<r\leq1\}$, it equals $\Col_r(\partial E)\times K$ (\lk{construction.15.1.7}{Construction\nobreakspace 15.1.7\null }).
\end{enumerate}
The two prescriptions agree on $\{\lambda(u)r_E<r<\lambda(u)\}$ (\lk{lemma.17.2.19}{Lemma\nobreakspace 17.2.19\null }).
\end{construction}

\begin{lemma}[Positive-mass radial shrinkings are normal radial families]
\label{lem:emod-positive-mass-shrinking-normal}
In the setting of \lk{construction.17.2.18}{Construction\nobreakspace 17.2.18\null }, the two prescriptions agree on their overlap $\{\lambda(u)r_E<r<\lambda(u)\}$, and $E^{[\lambda]}\in\Rad_{n,k}(\Delta^p\times K)$ has radial collar radius $r_E$ and boundary $\partial E$.
\end{lemma}
\begin{proof}[prf:emod-positive-mass-shrinking-normal]
Put $U_1=\{r<\lambda(u)\}$ and $U_2=\{\lambda(u)r_E<r\leq1\}$, two open sets covering $D^n\times\DSt{k}\times\Delta^p\times K$, and let $C=\Col_r(\partial E)\times K$ on $\{0<r\leq1\}$.
On $U_1$, put
\[
  f(x,T,q,u)=\bigl(x/\lambda(u),\,\Trunc_{\lambda(u)}(T)/\lambda(u),\,\samp_{\lambda(u)}(q)\bigr).
\]
The map $f$ preserves rows, and the first prescription is the component pullback $f^*E^\circ$.

\emph{Step~1: $f^*E^\circ=C$ on $\{\lambda(u)r_E\leq r<\lambda(u)\}$.}
On this set, $r_E\leq r/\lambda(u)<1$, so $f$ takes values where $E=\Col_r(\partial E)$ (\lk{section*.1922}{Definition\nobreakspace 15.1.8\null \nobreakspace\textup{{\textup  {(2)}}\null }}).
By \lk{section*.1258}{Lemma\nobreakspace 11.1.33\null \nobreakspace\textup{{\textup  {(i)}}\null }} and \lk{section*.1261}{Lemma\nobreakspace 11.1.33\null \nobreakspace\textup{{\textup  {(iv)}}\null }}, the radial sampling map (\lk{construction.15.1.5}{Construction\nobreakspace 15.1.5\null }) satisfies
\[
  \Phi_r\bigl(f(x,T,q,u)\bigr)=\Phi_r(x,T,q).
\]
Hence both partitions consist of the rowwise connected components of the preimages of the strata of $\Ang(\partial E)$ under $(x,T,q,u)\mapsto\Phi_r(x,T,q)$ (\lk{construction.15.1.7}{Construction\nobreakspace 15.1.7\null }, \lk{section*.1381}{Lemma\nobreakspace 13.3.3\null \nobreakspace\textup{{\textup  {(i)}}\null }}).
In particular, the two prescriptions agree on $U_1\cap U_2$.

\emph{Step~2: $f^*E^\circ\in\PLStrat$.}
Subdividing a finite affine triangulation of the compact convex polytope $D^n\times\DSt{k}\times\Delta^p$ so that the closures of the finitely many strata of $E$ are subcomplexes (\lk{proposition.A.11.8}{Proposition\nobreakspace A.11.8\null }) yields a finite affine triangulation of $D^n\times\DSt{k}\times\Delta^p$ compatible with $E$.
For each closed affine simplex $\sigma$ of this triangulation, the set $\{(t,tz):0\leq t\leq1,\ z\in\sigma\}$ is the affine simplex $\operatorname{conv}(\{(0,0)\}\cup(\{1\}\times\sigma))$, hence a compact subpolyhedron.
On $U_1$, the condition $f(x,T,q,u)\in\sigma$ means that the point $(\lambda(u),x,\Trunc_{\lambda(u)}(T),\Trunc_{\lambda(u)}(q))$ lies in this affine simplex.
This point depends piecewise linearly on $(x,T,q,u)$, so $f^{-1}(\sigma)$ is the intersection of $U_1$ with a compact subpolyhedron (\lk{lemma.11.1.24}{Lemma\nobreakspace 11.1.24\null }).
Hence $U_1$ has a locally finite triangulation compatible with the preimages of the strata of $E$ (\lk{proposition.A.11.8}{Proposition\nobreakspace A.11.8\null }, \lk{lemma.11.1.15}{Lemma\nobreakspace 11.1.15\null }).

Let $(x_0,T_0,q_0,u_0)\in U_1$.
Since $E^\circ$ is a coordinate-flag row germ (\lk{section*.1466}{Lemma\nobreakspace 13.4.45\null \nobreakspace\textup{{\textup  {(i)}}\null }}), \lk{lemma.15.1.21}{Lemma\nobreakspace 15.1.21\null } with $r_*=\varepsilon$ gives $W_0\in\PLStrat$ and a PL homeomorphism $\widehat\Xi\colon W_0\times J_h\xrightarrow{\cong}\Omega_0$ over the height $h$ onto an open neighbourhood $\Omega_0$ of $(x_0,\lambda(u_0),T_0,q_0)$.
Let $V_u\subseteq K$ be a connected open neighbourhood of $u_0$ with $\lambda(V_u)\subseteq J_h$.
Substituting $h=\lambda(u)$ gives a PL homeomorphism
\[
  W_0\times V_u\xrightarrow{\;\cong\;}O=\bigl\{(x,T,q,u):(x,\lambda(u),T,q)\in\Omega_0,\ u\in V_u\bigr\}
\]
(\lk{proposition.A.11.13}{Proposition\nobreakspace A.11.13\null }).
By \lk{lemma.15.1.21}{Lemma\nobreakspace 15.1.21\null }, the connected components of the evaluated strata in $\Omega_0$ are the images of the products $\Sigma\times J_h$ for the strata $\Sigma$ of $W_0$.
Their preimages in $O$ correspond to the connected sets $\Sigma\times V_u$, which are therefore the strata of $f^*E^\circ|_O$.
Since $W_0\times V_u\in\PLStrat$ (\lk{lemma.11.2.40}{Lemma\nobreakspace 11.2.40\null }, \lk{lemma.11.2.36}{Lemma\nobreakspace 11.2.36\null }), its basic chart at the point corresponding to $(x_0,T_0,q_0,u_0)$ gives a labelled basic chart of $f^*E^\circ$ there.
Hence $f^*E^\circ\in\PLStrat$ by \lk{lemma.11.3.11}{Lemma\nobreakspace 11.3.11\null }.

\emph{Step~3: $E^{[\lambda]}$ is a substratification, and $(E^{[\lambda]})^\circ$ is flagged-stratified.}
The set $U_2$ is contained in $\{r>\tfrac12\varepsilon r_E\}$, so $C|_{U_2}\in\PLStrat$ by the radial case of \lk{section*.1947}{Lemma\nobreakspace 15.1.30\null \nobreakspace\textup{{\textup  {(i)}}\null }}, \lk{lemma.11.2.40}{Lemma\nobreakspace 11.2.40\null }, and \lk{lemma.11.2.36}{Lemma\nobreakspace 11.2.36\null }.
By Steps~1 and~2 and \lk{lemma.13.3.6}{Lemma\nobreakspace 13.3.6\null }, $E^{[\lambda]}\in\PLStrat$.
Both prescriptions refine cubical faces times rows, so $E^{[\lambda]}$ is a substratification (\lk{definition.13.2.11}{Definition\nobreakspace 13.2.11\null }).

Fix $0\leq m\leq k$, put $S=\Row_m^k\times\Delta^p\times K$ and $S'=\Row_m^k\times\Delta^p$, and set $\mathcal E=(E^{[\lambda]})^\circ|_{\mathring D^n\times S}$.
Then $S$ and $S'$ are connected PL manifolds with boundary (\lk{lemma.13.2.23}{Lemma\nobreakspace 13.2.23\null }), and $\mathcal E\in\PLStrat$ (\lk{lemma.11.2.36}{Lemma\nobreakspace 11.2.36\null }, \lk{lemma.11.2.42}{Lemma\nobreakspace 11.2.42\null }).
Let $(x_0,T_0,q_0,u_0)\in\mathring D^n\times S$.
\begin{enumerate}[label=\textup{(\arabic*)}]
  \item Suppose $(x_0,T_0,q_0,u_0)\in U_1$.
    Since $E\in\Rad_{n,k,p}$, the restriction $E^\circ|_{\mathring D^n\times S'}$ admits a row chart at $f(x_0,T_0,q_0,u_0)$ over $S'$ (\lk{section*.1921}{Definition\nobreakspace 15.1.8\null \nobreakspace\textup{{\textup  {(1)}}\null }}, \lk{corollary.13.4.44}{Corollary\nobreakspace 13.4.44\null }).
    Applying \lk{lemma.15.1.20}{Lemma\nobreakspace 15.1.20\null } on $U_1\cap(\mathring D^n\times S)$ with $J_0=\varnothing$, $k'=k$, $m'=m$, $h=\lambda(u)$, and with $Z=\Trunc_{\lambda(u)}(T)$ when $k\geq1$, yields a row chart of $\mathcal E|_{O'}=(f^*E^\circ)|_{O'}$ on an open neighbourhood $O'\subseteq U_1\cap(\mathring D^n\times S)$ of $(x_0,T_0,q_0,u_0)$, which is a row chart of $\mathcal E$ at $(x_0,T_0,q_0,u_0)$ (\lk{lemma.15.2.25}{Lemma\nobreakspace 15.2.25\null }).
  \item Suppose $(x_0,T_0,q_0,u_0)\in U_2\cap\{r<1\}$, and set $O_2=(U_2\cap\{r<1\})\cap(\mathring D^n\times S)$.
    Then $\tfrac12\varepsilon r_E<\lambda(u_0)r_E<r(x_0)<1$.
    By the radial case of \lk{section*.1949}{Lemma\nobreakspace 15.1.30\null \nobreakspace\textup{{\textup  {(iii)}}\null }} with $r_*=\tfrac12\varepsilon r_E$, the restriction $\mathcal C_0=\Col_r(\partial E)|_{\{\frac12\varepsilon r_E<r<1\}\times S'}$ admits a row chart $\varphi\colon V\times\Cone(L)\xrightarrow{\cong}W$ of some spatial dimension $d$ at $(x_0,T_0,q_0)$ over $S'$, where $W\subseteq\{\tfrac12\varepsilon r_E<r<1\}\times S'$ is open, $V\subseteq\R^d\times S'$ is connected and relatively open, and $L\in\PLStrat$ is compact (\lk{definition.13.2.16}{Definition\nobreakspace 13.2.16\null }).
    Let $A'$ be the stratum of $\mathcal C_0$ containing $(x_0,T_0,q_0)$, so that $\varphi(V\times\{0\})=A'\cap W$, and write $\varphi(v_0,0)=(x_0,T_0,q_0)$ with $v_0\in V$.
    Because $V$ and $K$ are locally connected (\lk{lemma.13.2.23}{Lemma\nobreakspace 13.2.23\null }, \lk{lemma.11.2.40}{Lemma\nobreakspace 11.2.40\null }), the open truncated cones $\Cone_{<\rho}(L)$ with $\rho\in(0,1)$ form a neighbourhood basis of $0$ in $\Cone(L)$ (\lk{definition.11.1.28}{Definition\nobreakspace 11.1.28\null }), and $O_2$ is open, there exist a connected relatively open neighbourhood $V'\subseteq V$ of $v_0$, a radius $\rho\in(0,1)$, and a connected open neighbourhood $V_K\subseteq K$ of $u_0$ such that
    \[
      W'_0=\varphi\bigl(V'\times\Cone_{<\rho}(L)\bigr),
      \qquad
      W'=W'_0\times V_K\subseteq O_2.
    \]
    Let $\operatorname{sh}_\rho\colon\Cone(L)\xrightarrow{\cong}\Cone_{<\rho}(L)$ be a stratified PL isomorphism with $\operatorname{sh}_\rho(Q)=Q\cap\Cone_{<\rho}(L)$ for every stratum $Q$ of $\Cone(L)$ (\lk{lemma.11.2.38}{Lemma\nobreakspace 11.2.38\null }).
    Then the PL homeomorphism
    \[
      \psi\colon(V'\times V_K)\times\Cone(L)\xrightarrow{\;\cong\;}W',
      \qquad
      \psi(v,u',\nu)=\bigl(\varphi(v,\operatorname{sh}_\rho(\nu)),\,u'\bigr),
    \]
    lies over the connected relatively open subset $V'\times V_K\subseteq\R^d\times S$ in the coordinates $(\last_d,\pr_S)$.
    For every stratum $B$ of $\mathcal C_0$, the connected components of $B\cap W$ are the sets $\varphi(V\times Q)$ contained in $B$ as $Q$ ranges over the strata of $\Cone(L)$ (\lk{definition.11.2.44}{Definition\nobreakspace 11.2.44\null }), and each intersection $\varphi(V\times Q)\cap W'_0=\varphi(V'\times\operatorname{sh}_\rho(Q))$ is nonempty and connected.
    These intersections are therefore the connected components of $B\cap W'_0$.
    Since $W'\subseteq O_2$ and $V_K$ is connected, we have $\mathcal E|_{W'}=C|_{W'}$ (\lk{section*.1381}{Lemma\nobreakspace 13.3.3\null \nobreakspace\textup{{\textup  {(i)}}\null }}), and the pieces of $\mathcal E|_{W'}$ are the sets $\psi((V'\times V_K)\times Q)$ as $Q$ ranges over the strata of $\Cone(L)$.
    Moreover, $\psi((V'\times V_K)\times\{0\})=(A'\cap W'_0)\times V_K=(A'\times K)\cap W'$ is connected and contains $(x_0,T_0,q_0,u_0)$, so it equals $A_O\cap W'$ for the stratum $A_O$ of $\mathcal E|_{O_2}=C|_{O_2}$ containing $(x_0,T_0,q_0,u_0)$.
    Thus $\psi$ is a row chart of $\mathcal E|_{O_2}$ at $(x_0,T_0,q_0,u_0)$ (\lk{definition.13.2.16}{Definition\nobreakspace 13.2.16\null }), and hence a row chart of $\mathcal E$ at $(x_0,T_0,q_0,u_0)$ (\lk{lemma.15.2.25}{Lemma\nobreakspace 15.2.25\null }).
\end{enumerate}
Hence $(E^{[\lambda]})^\circ$ is flagged-stratified (\lk{corollary.13.4.44}{Corollary\nobreakspace 13.4.44\null }).

\emph{Step~4: $E^{[\lambda]}=C$ on $Y=\{r\geq r_E\}$.}
Both $E^{[\lambda]}|_Y$ and $C|_Y$ partition $Y$ into connected locally connected pieces, by compatible triangulations on $\{r>\tfrac12\varepsilon r_E\}$ refined to contain $Y$ (\lk{proposition.A.11.13}{Proposition\nobreakspace A.11.13\null }).
They agree on $Y\cap U_2$ by definition, and on $Y\cap U_1$ by Step~1, because $r_E\geq\lambda(u)r_E$.
By \lk{lemma.13.3.5}{Lemma\nobreakspace 13.3.5\null }, they coincide.
Hence $E^{[\lambda]}\in\Rad_{n,k}(\Delta^p\times K)$ with radial collar radius $r_E$ and boundary $\partial E$ (\lk{definition.15.1.8}{Definition\nobreakspace 15.1.8\null }).
\end{proof}

\begin{lemma}[Gluing and atom replacement in cluster arrays are normal]
\label{lem:emod-cluster-replacement-defined}
Let $n\geq1$ and $a,k\geq0$, and let $x=(a_{\mathrm{grid}},E,\mathcal K)\in\arrCl{n}{a}{k}{m}_p$ satisfy $m_i\geq1$ for every $1\leq i\leq n$ (\lk{definition.17.2.3}{Definition\nobreakspace 17.2.3\null }), with $a_{\mathrm{grid}}=(a_{i,j})_{1\leq i\leq n,\,0\leq j\leq m_i}$.
Fix $q\in\Delta^p$ and put $R_x(q)=\prod_{i=1}^n[a_{i,0}(q),a_{i,m_i}(q)]$.
Let $F_q$ be the partition on $R_x(q)$ obtained from the initial cell families $(e_0^*E_I)_q$ by repeated facet gluing, forgetting the internal grid faces and taking connected components (\lk{construction.14.3.5}{Construction\nobreakspace 14.3.5\null }, \lk{section*.1653}{Lemma\nobreakspace 14.3.6\null \nobreakspace\textup{{\textup  {(iii)}}\null }}).
For each $\mathbf B\in\mathcal K$, let $a_{\mathbf B}\colon D^n\xrightarrow{\cong}B_k(q)$ be the coordinatewise affine identification and put $F_{\mathbf B}=a_{\mathbf B}^*(F_q\|_{B_k(q)})$.
Then:
\begin{enumerate}[label=\textup{(\roman*)}]
  \item\ilb{item:emod-cluster-replacement-defined-glued}
    $F_q$ is independent of the order of gluing and belongs to $\Norm_{n,0,0}$ on $R_x(q)$;
  \item\ilb{item:emod-cluster-replacement-defined-replaced}
    for every $\mathbf B\in\mathcal K$, $B_k(q)$ is collared in $F_q$ and $F_{\mathbf B}\in\Norm_{n,0,0}$ on $D^n$, and for every $\delta'\in(0,1/16)$ such that $8\delta'$ is a common collar width of all face families of $\partial F_{\mathbf B}$ ($\mathbf B\in\mathcal K$), $\operatorname{AtRep}_{\delta'}(F_q;(a_{\mathbf B})_{\mathbf B\in\mathcal K})$ belongs to $\Norm_{n,0,0}$ on $R_x(q)$ and equals $F_q$ outside $\bigcup_{\mathbf B\in\mathcal K}B_k(q)$.
\end{enumerate}
\end{lemma}
\begin{proof}[prf:emod-cluster-replacement-defined]
Repeated facet gluing gives $F_q\in\Norm_{n,0,0}$ on $R_x(q)$ (\lk{section*.1653}{Lemma\nobreakspace 14.3.6\null \nobreakspace\textup{{\textup  {(iii)}}\null }}).
By the local restrictions in the same clause, $F_q$ agrees with the cell families in the interiors of the cells and, near every internal grid face, with the product of their common collar profile with open intervals.
This local description does not depend on the order of gluing, so neither does $F_q$ (\lk{lemma.13.3.5}{Lemma\nobreakspace 13.3.5\null }).
For each $\mathbf B\in\mathcal K$, choose a chart $\phi_{\mathbf B}$ certifying $((B_0\boxin\cdots\boxin B_k\boxin Q_{\mathbf B}),E\|_{Q_{\mathbf B}})\in(\sNest_{a,k+1})_p$ (\lk{section*.2120}{Definition\nobreakspace 17.2.3\null \nobreakspace\textup{{\textup  {(3)}}\null }}).
Since $D_{k+1}$ is collared in $\phi_{\mathbf B}^*(E\|_{Q_{\mathbf B}})$, its restriction is normal (\lk{section*.2064}{Lemma\nobreakspace 17.1.10\null \nobreakspace\textup{{\textup  {(i)}}\null }}), as is its base change along $e_0$ and $q$ (\lk{section*.1553}{Theorem\nobreakspace 13.9.1\null \nobreakspace\textup{{\textup  {(iv)}}\null }}), and coordinate transport from $\phi_{\mathbf B}(-,q)|_{D_{k+1}}$ to $a_{\mathbf B}$ gives $F_{\mathbf B}\in\Norm_{n,0,0}$ on $D^n$ (\lk{section*.1651}{Lemma\nobreakspace 14.3.6\null \nobreakspace\textup{{\textup  {(i)}}\null }}).
Moreover, $B_k(q)$ is collared in $F_q$ by \lk{section*.2088}{Lemma\nobreakspace 17.1.29\null \nobreakspace\textup{{\textup  {(i)}}\null }} and \lk{section*.2058}{Lemma\nobreakspace 17.1.7\null \nobreakspace\textup{{\textup  {(ii)}}\null }}.
Therefore \lk{construction.17.2.1}{Construction\nobreakspace 17.2.1\null } and \lk{lemma.17.2.2}{Lemma\nobreakspace 17.2.2\null } yield~\lk{section*.2140}{\textup{{\textup  {(ii)}}\null }}.
\end{proof}

\begin{construction}[The replaced family of a cluster array]
\label{con:emod-cluster-replacement}
In the setting of \lk{lemma.17.2.20}{Lemma\nobreakspace 17.2.20\null }, choose $\delta'\in(0,1/16)$ such that $8\delta'$ is a common collar width of all face families of $\partial F_{\mathbf B}$ for every $\mathbf B\in\mathcal K$.
Define the \emph{replaced family} of $x$ at $q$ to be
\[
  \operatorname{AtRep}_q(x)=\operatorname{AtRep}_{\delta'}\bigl(F_q;\,(a_{\mathbf B})_{\mathbf B\in\mathcal K}\bigr)\in\Norm_{n,0,0}
\]
on $R_x(q)$ (\lk{construction.17.2.1}{Construction\nobreakspace 17.2.1\null }, \lk{lemma.17.2.20}{Lemma\nobreakspace 17.2.20\null }, \lk{convention.14.3.3}{Convention\nobreakspace 14.3.3\null }).
\end{construction}

\begin{definition}[Cluster-admissible arrays]
\label{def:emod-cluster-admissible}
Let $n\geq1$ and $a,k\geq0$, and let $m\in(\Delta_{\inj}^{\op})^n$.
\begin{enumerate}[label=\textup{(\arabic*)}]
  \item\ilb{item:emod-cluster-admissible-slicing-partitions}
    Suppose $m_i\geq1$ for every $1\leq i\leq n$, let $x=(a_{\mathrm{grid}},E,\mathcal K)\in\arrCl{n}{a}{k}{m}_p$, and let $q\in\Delta^p$, with root rectangle $R_x(q)$ and replaced family $\operatorname{AtRep}_q(x)$ (\lk{construction.17.2.21}{Construction\nobreakspace 17.2.21\null }).
    A slicing partition $P$ of $R_x(q)$ refining $a_{\mathrm{grid}}(q)$ is \emph{cluster-admissible} on $x$ at $q$ if it is presented by a transverse binary slicing tree for $\operatorname{AtRep}_q(x)$ (\lk{definition.14.7.5}{Definition\nobreakspace 14.7.5\null }) whose separators are disjoint from $\bigcup_{\mathbf B\in\mathcal K}B_k(q)$, and every leaf $C\in P$ satisfies one of the following:
    \begin{enumerate}[label=\textup{(\alph*)}]
      \item\ilb{item:emod-cluster-admissible-leaf-lower}
        $C$ is vertex-free on $\operatorname{AtRep}_q(x)$ (\lk{definition.14.7.12}{Definition\nobreakspace 14.7.12\null }) and contains no cluster box $B_k(q)$;
      \item\ilb{item:emod-cluster-admissible-leaf-cone}
        $C$ is an intrinsic normal cone of $\operatorname{AtRep}_q(x)$ (\lk{definition.14.7.12}{Definition\nobreakspace 14.7.12\null }) containing at most one cluster box $B_k(q)$.
    \end{enumerate}
  \item\ilb{item:emod-cluster-admissible-subcomplex-arrays}
    Put $\ArrCl{n}{a}{k,\mathrm{adm}}(m)=\Mov^{\geq0}_{n,a}(m)$ if some $m_i=0$.
    Otherwise let $\ArrCl{n}{a}{k,\mathrm{adm}}(m)\subseteq\arrCl{n}{a}{k}{m}$ consist of the simplices $x$ admitting a cluster-admissible partition at every $q\in\Delta^p$.
\end{enumerate}
\end{definition}

\begin{lemma}[Collar strata meet every radial slice]
\label{lem:emod-collar-radial-connectivity}
Let $n\geq1$, $p\geq0$, $\beta\in\ProfOp_{n,0,p}$ and $q\in\Delta^p$, and let $I\subseteq(0,1)$ be a nonempty interval.
Let $h$ be either $r$, or a radius function on $[r_0,1]\times\Delta^p$ (\lk{definition.15.1.2}{Definition\nobreakspace 15.1.2\null }) for some $r_0\in(0,1)$ such that $I\subseteq[r_0,1)$ and $\beta$ has a common collar width greater than $1-r_0$ (\lk{definition.13.8.14}{Definition\nobreakspace 13.8.14\null }).
Then every stratum of $\Col_h(\beta)|_{\{r\in I\},q}$ (\lk{construction.15.1.7}{Construction\nobreakspace 15.1.7\null }) meets $\{r=\rho\}$ for every $\rho\in I$.
\end{lemma}
\begin{proof}[prf:emod-collar-radial-connectivity]
The collar trivialization $\Theta_h$ is a PL homeomorphism over $(r,q)$ that carries $\Col_h(\beta)|_{\{r\in I\}}$ onto $\Ang(\beta)\times I$ (\lk{section*.1940}{Lemma\nobreakspace 15.1.28\null \nobreakspace\textup{{\textup  {(i)}}\null }}, \lk{section*.1942}{Lemma\nobreakspace 15.1.28\null \nobreakspace\textup{{\textup  {(iii)}}\null }}, and \lk{section*.1945}{Lemma\nobreakspace 15.1.28\null \nobreakspace\textup{{\textup  {(vi)}}\null }} for $h=r$).
Let $S$ be a stratum of $\Col_h(\beta)|_{\{r\in I\},q}$, and let $(z,t,q)$ be the image under $\Theta_h$ of a point of $S$.
The connected set $\{(z,\rho,q):\rho\in I\}$ lies in one stratum of $\Ang(\beta)\times I$, so its preimage under $\Theta_h$ lies in $S$ (\lk{definition.13.2.9}{Definition\nobreakspace 13.2.9\null }).
This preimage meets $\{r=\rho\}$ for every $\rho\in I$.
\end{proof}

\begin{lemma}[Boxwise comparisons relative to the boundary glue]
\label{lem:emod-boxwise-comparison}
Let $n\geq1$, let $S_0,S_1\in\Norm_{n,0,0}$ on a box $R\subseteq\R^n$, and let $B^{(1)},\ldots,B^{(m)}\subseteq R$ be pairwise disjoint boxes.
Suppose that, for every $1\leq j\leq m$ and $i\in\{0,1\}$, $B^{(j)}$ is collared in $S_i$ (\lk{definition.17.1.6}{Definition\nobreakspace 17.1.6\null }) or is a node of a transverse binary slicing tree for $S_i$ (\lk{definition.14.7.5}{Definition\nobreakspace 14.7.5\null }).
Suppose that $S_0$ and $S_1$ have the same restrictions to $R\setminus\bigcup_{j=1}^mB^{(j)}$ and to $\partial R$, and that for every $1\leq j\leq m$ there is a face-preserving stratified PL isomorphism $\psi_j\colon S_0\|_{B^{(j)}}\xrightarrow{\cong}S_1\|_{B^{(j)}}$ equal to $\id_{\partial B^{(j)}}$ on $\partial B^{(j)}$.
Then the map $\Psi\colon R\xrightarrow{\cong}R$ equal to $\psi_j$ on each $B^{(j)}$ and to $\id$ elsewhere is a face-preserving stratified PL isomorphism $S_0\xrightarrow{\cong}S_1$.
\end{lemma}
\begin{proof}[prf:emod-boxwise-comparison]
Because the boxes $B^{(j)}$ are pairwise disjoint and each $\psi_j$ fixes $\partial B^{(j)}$ pointwise, $\Psi$ is a PL homeomorphism of $R$ fixing $\partial R$ pointwise (\lk{proposition.A.11.2}{Proposition\nobreakspace A.11.2\null }).
For $i\in\{0,1\}$ and $x\in R$, let $d_i(x)$ be the dimension of the stratum of $S_i$ through $x$.

\emph{Step~1: $d_1\circ\Psi=d_0$.}
Every component of the intersection of a stratum with an open subset of $R$ has the dimension of this stratum (\lk{section*.1296}{Proposition\nobreakspace 11.2.31\null \nobreakspace\textup{{\textup  {(i)}}\null }}).
Hence the equality holds on $R\setminus\bigcup_jB^{(j)}$, where the restrictions agree, and on $\operatorname{int}(B^{(j)})$, where $\psi_j$ carries $S_0$ to $S_1$.
It holds on $\partial R$, because every stratum of $S_i$ meeting $\partial R$ is contained in $\partial R$.

Let $y\in\partial B^{(j)}\cap\operatorname{int}(R)$, let $J$ be the set of active coordinates of $B^{(j)}$ at $y$, and let $i\in\{0,1\}$.
We can move the coordinates of $y$ in $J$ outward by small positive amounts inside the stratum of $S_i$ through $y$.
If $B^{(j)}$ is collared in $S_i$, this is the $J$-invariance of $S_i$ near $y$.
If $B^{(j)}$ is a transverse node, then the coordinates in $J$ are base coordinates of a row chart of $S_i$ at $y$ (\lk{section*.1767}{Lemma\nobreakspace 14.7.9\null \nobreakspace\textup{{\textup  {(ii)}}\null }}), and we move them along the zero section.
Thus $y$ is a limit of points $z\in R\setminus\bigcup_lB^{(l)}$ with $d_{1-i}(z)=d_i(z)=d_i(y)$.
By \lk{section*.1297}{Proposition\nobreakspace 11.2.31\null \nobreakspace\textup{{\textup  {(ii)}}\null }}, $d_{1-i}(y)\leq d_i(y)$.
For $i=0$ and $i=1$ together, this gives $d_0(y)=d_1(y)$, and $\Psi(y)=y$.

\emph{Step~2: $\Psi$ carries the strata of $S_0$ onto the strata of $S_1$.}
By \lk{section*.1297}{Proposition\nobreakspace 11.2.31\null \nobreakspace\textup{{\textup  {(ii)}}\null }}, every $d$-dimensional stratum of $S_i$ is open and closed in $\{x\in R:d_i(x)=d\}$.
The $d$-dimensional strata of $S_i$ are therefore the connected components of this set, and $\Psi$ maps $\{d_0=d\}$ homeomorphically onto $\{d_1=d\}$ by Step~1.
\end{proof}

\begin{lemma}[Intrinsic normal cones with equal boundary are isomorphic relative to the boundary]
\label{lem:emod-cone-comparison}
Let $n\geq1$, and let $A_0,A_1\in\Norm_{n,0,0}$ on $D^n$ be intrinsic normal cones (\lk{definition.14.7.12}{Definition\nobreakspace 14.7.12\null }) with $\partial A_0=\partial A_1$.
Then there exists a face-preserving stratified PL isomorphism $A_0\xrightarrow{\cong}A_1$ equal to $\id_{\partial D^n}$ on $\partial D^n$.
\end{lemma}
\begin{proof}[prf:emod-cone-comparison]
Put $\beta_0=\partial A_0=\partial A_1$.
By \lk{section*.1785}{Theorem\nobreakspace 14.7.19\null \nobreakspace\textup{{\textup  {(iii)}}\null }}, $\partial^{\mathrm{ang}}(A_0)=\Ang(\beta_0)=\partial^{\mathrm{ang}}(A_1)$.
Applying \lk{theorem.14.7.19}{Theorem\nobreakspace 14.7.19\null } with $Q=D=D^n$ yields face-preserving stratified PL isomorphisms $\psi_i\colon A_i\xrightarrow{\cong}\overline\Cone_{D^n}(\Ang(\beta_0))$ ($i\in\{0,1\}$) equal to $\id_{\partial D^n}$ on $\partial D^n$.
The composite $\psi_1^{-1}\circ\psi_0\colon A_0\xrightarrow{\cong}A_1$ is a face-preserving stratified PL isomorphism equal to $\id_{\partial D^n}$ on $\partial D^n$.
\end{proof}

\begin{hypothesis}[Replaced radial-collar families]
\label{hyp:emod-replaced-collar}
Let $n\geq1$, $p\geq0$, $q\in\Delta^p$, and $\delta'\in(0,1/16)$; we use \lk{convention.15.1.1}{Convention\nobreakspace 15.1.1\null } and \lk{notation.11.1.32}{Notation\nobreakspace 11.1.32\null }.
Let $\beta\in\ProfOp_{n,0,p}$ be a boundary profile such that $8\delta'$ is a common collar width of all face families of $\beta$, put $A_{\mathrm{rad}}=\operatorname{RAtom}^{\mathrm{pc}}(\beta,\delta')|_q\in\Norm_{n,0,0}$ (\lk{definition.15.2.31}{Definition\nobreakspace 15.2.31\null }, \lk{lemma.15.2.32}{Lemma\nobreakspace 15.2.32\null }), and let $\check h_{\delta'/2}$ be the interpolated collar radius function of \lk{construction.15.1.45}{Construction\nobreakspace 15.1.45\null } and \lk{lemma.15.2.30}{Lemma\nobreakspace 15.2.30\null } on $[1-2\delta',1]$.
Let $r_*\in(0,1]$, let $F_{\mathrm{out}}\in\Norm_{n,0,0}$ on $D^n$ satisfy $\partial F_{\mathrm{out}}=\beta|_q$ and contain $D_{r_*}$ as a collared cube when $r_*<1$ (\lk{definition.17.1.6}{Definition\nobreakspace 17.1.6\null }), let $f\colon D^n\xrightarrow{\cong}D_{r_*}$ be a coordinatewise strictly increasing PL homeomorphism, and let $\delta''\in(0,1/16)$ be such that $8\delta''$ is a common collar width of all face families of $\partial f^*(F_{\mathrm{out}}\|_{D_{r_*}})$.
Set $A=\operatorname{AtRep}_{\delta''}(F_{\mathrm{out}};f)$ when $r_*<1$ (\lk{construction.17.2.1}{Construction\nobreakspace 17.2.1\null }) and $A=f_*\operatorname{RAtom}^{\mathrm{pc}}(\partial f^*F_{\mathrm{out}},\delta'')$ when $r_*=1$.
Assume that one of the following two collar conditions holds:
\begin{enumerate}[label=\textup{(\arabic*)}]
  \item\ilb{item:emod-atom-comparison-case-collar}
    $r_*\in[1-\tfrac72\delta',1]$ and there exists a radius function $h$ on $[1-4\delta',1]$ (\lk{definition.15.1.2}{Definition\nobreakspace 15.1.2\null }) such that $F_{\mathrm{out}}|_{\{r_*\leq r\leq1\}}=\Col_h(\beta)|_{\{r_*\leq r\leq1\},q}$;
  \item\ilb{item:emod-atom-comparison-case-shrunk}
    there exist $\lambda\in(0,1]$ and a radius function $h'$ on $[1-4\delta',1]$ with $h'(r)=r$ on $[1-2\delta',1]$ such that $r_*=\lambda(1-\tfrac72\delta')$ and $F_{\mathrm{out}}$ satisfies
    \begin{equations*}[rL1l]
      F_{\mathrm{out}}&=\Col_{\check h_{\delta'/2}}(\beta)|_q & \text{on }\{1-2\delta'\leq r\leq1\},\\
      F_{\mathrm{out}}&=\Col_r(\beta)|_q & \text{on }\{\lambda(1-2\delta')<r\leq1-\delta'\},\\
      (x\mapsto x/\lambda)_*F_{\mathrm{out}}&=\Col_{h'}(\beta)|_{\samp_\lambda(q)} & \text{on }\{1-\tfrac72\delta'\leq r<\min(1,(1-\delta')/\lambda)\}.
    \end{equations*}
\end{enumerate}
\end{hypothesis}

\begin{lemma}[Replacing the inner cube by an atom gives a normal cone]
\label{lem:emod-replaced-cone}
Assume \lk{hypothesis.17.2.26}{Hypothesis\nobreakspace 17.2.26\null }.
Then $A\in\Norm_{n,0,0}$ with $\partial A=\beta|_q$, and there exists a face-preserving stratified PL isomorphism $A\xrightarrow{\cong}A_{\mathrm{rad}}$ equal to $\id_{\partial D^n}$ on $\partial D^n$.
\end{lemma}
\begin{proof}[prf:emod-replaced-cone]
\emph{Step~1: $A$ is an intrinsic normal cone in $\Norm_{n,0,0}$ with $\partial A=\beta|_q$.}
When $r_*=1$, $A=f_*\operatorname{RAtom}^{\mathrm{pc}}(\partial f^*F_{\mathrm{out}},\delta'')$ is an intrinsic normal cone with $\partial A=\partial F_{\mathrm{out}}=\beta|_q$ (\lk{lemma.15.2.32}{Lemma\nobreakspace 15.2.32\null }, \lk{section*.1651}{Lemma\nobreakspace 14.3.6\null \nobreakspace\textup{{\textup  {(i)}}\null }}, \lk{lemma.14.7.18}{Lemma\nobreakspace 14.7.18\null }).
Assume now that $r_*<1$.
By \lk{lemma.17.2.2}{Lemma\nobreakspace 17.2.2\null }, $A\in\Norm_{n,0,0}$ with $\partial A=\partial F_{\mathrm{out}}=\beta|_q$.
Let $T$ be a stratum of $F_{\mathrm{out}}|_{\{r_*<r<1\}}$.
We show that $T$ contains points $z$ with $r(z)$ arbitrarily close to $r_*$.
Then $\overline T\cap\partial D_{r_*}\neq\varnothing$, and $A$ is an intrinsic normal cone by \lk{lemma.17.2.12}{Lemma\nobreakspace 17.2.12\null }.
\begin{enumerate}[label=\textup{(\arabic*)}]
  \item In case~\lk{section*.2149}{\textup{{\textup  {(1)}}\null }}, $F_{\mathrm{out}}=\Col_h(\beta)|_q$ on $\{r_*<r<1\}$, and $T$ meets $\{r=\rho\}$ for every $\rho\in(r_*,1)$ by \lk{lemma.17.2.23}{Lemma\nobreakspace 17.2.23\null }.
  \item In case~\lk{section*.2150}{\textup{{\textup  {(2)}}\null }}, put $r_b=\lambda(1-\tfrac32\delta')$; then $r_*<\lambda(1-2\delta')<r_b<\min(\lambda,1-\delta')$.
    We apply \lk{lemma.17.2.23}{Lemma\nobreakspace 17.2.23\null } up to three times, starting at a point of $T$.
    From $\{1-\delta'\leq r<1\}$, the collar $\Col_{\check h_{\delta'/2}}(\beta)|_q$ leads to a point of $T$ with $r=1-\delta'$.
    From $\{r_b\leq r\leq1-\delta'\}$, the collar $\Col_r(\beta)|_q$ leads to a point of $T$ with $r=r_b$.
    From $\{r_*<r\leq r_b\}$, the collar $\Col_{h'}(\beta)|_{\samp_\lambda(q)}$ on $\{1-\tfrac72\delta'<r\leq1-\tfrac32\delta'\}$, rescaled by $x\mapsto\lambda x$, leads to points of $T$ with $r$ arbitrarily close to $r_*$.
\end{enumerate}

\emph{Step~2: $A_{\mathrm{rad}}$ is an intrinsic normal cone with $\partial A_{\mathrm{rad}}=\beta|_q$.}
By \lk{lemma.15.2.32}{Lemma\nobreakspace 15.2.32\null } and \lk{section*.1794}{Proposition\nobreakspace 14.7.21\null \nobreakspace\textup{{\textup  {(i)}}\null }}, $\operatorname{RAtom}^{\mathrm{pc}}(\beta,\delta')$ has boundary $\beta$, and its fibres over the vertices of $\Delta^p$ are intrinsic normal cones.
By \lk{section*.1556}{Proposition\nobreakspace 13.10.1\null \nobreakspace\textup{{\textup  {(i)}}\null }}, its fibre $A_{\mathrm{rad}}$ over $q$ is isomorphic to a vertex fibre by a face-preserving stratified PL isomorphism, so it is an intrinsic normal cone (\lk{lemma.14.7.18}{Lemma\nobreakspace 14.7.18\null }).

By Steps~1 and~2, \lk{lemma.17.2.25}{Lemma\nobreakspace 17.2.25\null } gives a face-preserving stratified PL isomorphism $A\xrightarrow{\cong}A_{\mathrm{rad}}$ equal to $\id_{\partial D^n}$ on $\partial D^n$.
\end{proof}

\begin{lemma}[Small replacements compare to the radial atom inside the small cube]
\label{lem:emod-replaced-cone-local}
Assume case~\lk{section*.2150}{\textup{{\textup  {(2)}}\null }} of \lk{hypothesis.17.2.26}{Hypothesis\nobreakspace 17.2.26\null } with $\lambda<1/4$, and put $r'_\lambda=\lambda(1-\delta')<\lambda$.
Then $A=A_{\mathrm{rad}}$ on $\{\lambda(1-2\delta')<r\leq1\}$, and there exists a face-preserving stratified PL isomorphism $A\xrightarrow{\cong}A_{\mathrm{rad}}$ equal to $\id$ on $D^n\setminus\operatorname{int}(D_{r'_\lambda})$, hence on $D^n\setminus\operatorname{int}(D_\lambda)$.
\end{lemma}
\begin{proof}[prf:emod-replaced-cone-local]
Since $\delta'<1/16$, the radii satisfy
\[
  r_*=\lambda\bigl(1-\tfrac72\delta'\bigr)
  <\lambda(1-2\delta')
  <r_b=\lambda\bigl(1-\tfrac32\delta'\bigr)
  <r'_\lambda=\lambda(1-\delta')
  <\lambda<\tfrac14<1-2\delta'<1-\delta'.
\]
Set $U=\{\lambda(1-2\delta')<r\leq1\}$, an open neighbourhood of $D^n\setminus\operatorname{int}(D_{r'_\lambda})$.
On $\{\lambda(1-2\delta')<r<1-\delta'\}$, both $A$ and $A_{\mathrm{rad}}$ equal $\Col_r(\beta)|_q$, and on $\{1-2\delta'<r\leq1\}$, both equal $\Col_{\check h_{\delta'/2}}(\beta)|_q$ (\lk{definition.15.2.31}{Definition\nobreakspace 15.2.31\null }, \lk{lemma.15.2.30}{Lemma\nobreakspace 15.2.30\null }, \lk{construction.15.1.45}{Construction\nobreakspace 15.1.45\null }).
By \lk{lemma.13.3.5}{Lemma\nobreakspace 13.3.5\null } on this open cover of $U$, we obtain $A|_U=A_{\mathrm{rad}}|_U$.

\emph{Step~1: $D_{r'_\lambda}$ is a transverse node for both $A$ and $A_{\mathrm{rad}}$.}
For $0\leq j\leq n$, put $Q_j=[-1,1]^j\times[-r'_\lambda,r'_\lambda]^{n-j}$.
For $j=n,n-1,\ldots,1$ in turn, we cut $Q_j$ along $x_j=-r'_\lambda$ and then along $x_j=r'_\lambda$, keeping the middle box $Q_{j-1}$.
This starts at $Q_n=D^n$ and ends at $Q_0=D_{r'_\lambda}$.

Fix $E\in\{A,A_{\mathrm{rad}}\}$, and for $z\in U$ with $r(z)<1$ let $E_z$ be the stratum of $E^\circ$ through $z$.
Near $z$, $E$ equals $\Col_r(\beta)|_q$ or $\Col_{\check h_{\delta'/2}}(\beta)|_q$.
By \lk{section*.1948}{Lemma\nobreakspace 15.1.30\null \nobreakspace\textup{{\textup  {(ii)}}\null }}, and since restricting the row charts of \lk{section*.1949}{Lemma\nobreakspace 15.1.30\null \nobreakspace\textup{{\textup  {(iii)}}\null }} to $q$ preserves relative spatial dimensions,
\begin{equation}\label{eq:emod-replaced-cone-local-dimension}
  \dim E_z\geq n-\min J_{\max}(z)+1
\end{equation}
(\lk{notation.15.1.22}{Notation\nobreakspace 15.1.22\null }).
Let $1\leq j\leq n$, let $x\in Q_j$ with $\abs{x_j}=r'_\lambda$, and let $S$ be a spatial-interior stratum of $E\|_{Q_j}$ with $x\in\overline S$.
We show that $\dim S\geq n-j+1$.
The set $S$ is open in a stratum $T$ of $E^\circ$, so $\dim S=\dim T$.
Moreover $\abs{x_m}\leq r'_\lambda$ for every $m>j$, and $r(x)\geq r'_\lambda>\lambda(1-2\delta')$, so $x\in U$.
\begin{enumerate}[label=\textup{(\alph*)}]
  \item Suppose $r(x)<1$.
    If $\abs{x_m}>r'_\lambda$ for some $m<j$, then all indices in $J_{\max}(x)$ precede $j$; otherwise $j\in J_{\max}(x)$.
    In both cases $\min J_{\max}(x)\leq j$.
    Since $x\in\overline T$, the frontier inequality (\lk{section*.1297}{Proposition\nobreakspace 11.2.31\null \nobreakspace\textup{{\textup  {(ii)}}\null }}) and \lk{equation.17.3}{Equation\nobreakspace 17.3\null } give $\dim S=\dim T\geq\dim E_x\geq n-j+1$.
  \item Suppose $r(x)=1$.
    Since $\abs{x_m}\leq r'_\lambda<1$ for every $m\geq j$, there exists $i<j$ with $\abs{x_i}=1$.
    Choose $z\in S\cap U$ so close to $x$ that $\abs{z_i}>\abs{z_m}$ for every $m\geq j$.
    Then $r(z)<1$ and $\min J_{\max}(z)<j$, so \lk{equation.17.3}{Equation\nobreakspace 17.3\null } gives $\dim S=\dim E_z>n-j+1$.
\end{enumerate}
Thus $Q_j\cap\{\abs{x_j}=r'_\lambda\}$ is disjoint from $Z_{n-j}(E\|_{Q_j})$ (\lk{notation.14.7.4}{Notation\nobreakspace 14.7.4\null }), hence from $Z_{n-j}(E\|_{Q'})$ for the parent $Q'\subseteq Q_j$ of the second cut (\lk{lemma.14.7.6}{Lemma\nobreakspace 14.7.6\null }).
All cuts are therefore transverse (\lk{section*.1763}{Definition\nobreakspace 14.7.5\null \nobreakspace\textup{{\textup  {(1)}}\null }}), and $D_{r'_\lambda}$ is a node of a transverse binary slicing tree for both $A$ and $A_{\mathrm{rad}}$.

\emph{Step~2: $\partial^{\mathrm{ang}}(A\|_{D_{r'_\lambda}})=\partial^{\mathrm{ang}}(A_{\mathrm{rad}}\|_{D_{r'_\lambda}})$.}
Set $U_{\mathrm{open}}=\{\lambda(1-2\delta')<r<1-\delta'\}$, on which both $A$ and $A_{\mathrm{rad}}$ equal $\Col_r(\beta)|_q$.
By \lk{lemma.15.1.28}{Lemma\nobreakspace 15.1.28\null }, $\Theta_r(-,q)$ identifies $\Col_r(\beta)|_{U_{\mathrm{open}},q}$ with $\Ang(\beta)|_q\times(\lambda(1-2\delta'),1-\delta')$, preserving $r$ and all open faces of $\partial D_{r'_\lambda}$ (\lk{section*.1940}{Lemma\nobreakspace 15.1.28\null \nobreakspace\textup{{\textup  {(i)}}\null }}).
Let $E_\partial=\Col_r(\beta)|_{\{r=r'_\lambda\},q}\in\PLStrat$ be the induced stratification of $\partial D_{r'_\lambda}$.
Each stratum $L$ of $E_\partial$ satisfies $\Theta_r(L,q)=L'\times\{r'_\lambda\}$ for a unique stratum $L'$ of $\Ang(\beta)|_q$; these strata $L$ correspond bijectively to the strata $P_L^{\mathrm{amb}}=\Theta_r(-,q)^{-1}(L'\times(\lambda(1-2\delta'),1-\delta'))$ of $\Col_r(\beta)|_{U_{\mathrm{open}},q}$ and to their inner traces $P_L=P_L^{\mathrm{amb}}\cap\operatorname{int}(D_{r'_\lambda})$, with $\dim P_L=\dim L+1$.
Fix $E\in\{A,A_{\mathrm{rad}}\}$.
Each boundary stratum $C$ of $E\|_{D_{r'_\lambda}}$ in an open face of $\partial D_{r'_\lambda}$ lies in a unique stratum $L$ of $E_\partial$, and its normal continuation $\operatorname{cont}_{E\|_{D_{r'_\lambda}}}(C)$ is the unique spatial-interior stratum of $E\|_{D_{r'_\lambda}}$ containing $P_L$ (\lk{lemma.14.7.10}{Lemma\nobreakspace 14.7.10\null }, \lk{definition.14.7.11}{Definition\nobreakspace 14.7.11\null }, \lk{section*.1767}{Lemma\nobreakspace 14.7.9\null \nobreakspace\textup{{\textup  {(ii)}}\null }}).
Therefore, for every spatial-interior stratum $S$ of $E\|_{D_{r'_\lambda}}$,
\[
  \bigcup_{\operatorname{cont}_{E\|_{D_{r'_\lambda}}}(C)=S}C=\bigcup_{P_L\subseteq S}L.
\]
Every stratum $L$ in the right-hand union has dimension $\dim S-1$.
By \lk{section*.1297}{Proposition\nobreakspace 11.2.31\null \nobreakspace\textup{{\textup  {(ii)}}\null }}, distinct strata of $E_\partial$ of equal dimension are mutually separated, so the connected components of the left-hand union are the individual strata $L$ of $E_\partial$ with $P_L\subseteq S$.
By \lk{section*.1771}{Definition\nobreakspace 14.7.12\null \nobreakspace\textup{{\textup  {(1)}}\null }}, we obtain $\partial^{\mathrm{ang}}(A\|_{D_{r'_\lambda}})=E_\partial=\partial^{\mathrm{ang}}(A_{\mathrm{rad}}\|_{D_{r'_\lambda}})$.

\emph{Step~3: there is a face-preserving stratified PL isomorphism $A\cong A_{\mathrm{rad}}$ equal to $\id$ on $D^n\setminus\operatorname{int}(D_{r'_\lambda})$.}
We verify \lk{section*.1782}{Theorem\nobreakspace 14.7.19\null \nobreakspace\textup{{\textup  {(i)}}\null }\nobreakspace\textup{{\textup  {(b)}}\null }} for both $A_{\mathrm{rad}}\|_{D_{r'_\lambda}}$ and $A\|_{D_{r'_\lambda}}$.
For $A_{\mathrm{rad}}\|_{D_{r'_\lambda}}$, $\{0\}$ is a spatial-interior $0$-stratum (\lk{lemma.15.2.32}{Lemma\nobreakspace 15.2.32\null }).
Let $S$ be a spatial-interior stratum of $A_{\mathrm{rad}}\|_{D_{r'_\lambda}}$ different from $\{0\}$, and pick $x_0\in S$ with $r_0=r(x_0)\in(0,r'_\lambda)$.
For every $\rho\in(0,r_0)$, \lk{lemma.17.2.23}{Lemma\nobreakspace 17.2.23\null } on the closed annulus $\{\rho\leq r\leq r_0\}$ gives a point $y_\rho\in S$ with $\norm{y_\rho}_\infty=\rho$; letting $\rho\to0^+$ gives $0\in\overline S$.
For $A\|_{D_{r'_\lambda}}$, put $o=f(0)\in\operatorname{int}(D_{r_*})$; then $\{o\}$ is a spatial-interior $0$-stratum of $A\|_{D_{r'_\lambda}}$ (\lk{lemma.15.2.32}{Lemma\nobreakspace 15.2.32\null }), and by \lk{construction.17.2.1}{Construction\nobreakspace 17.2.1\null } and \lk{lemma.17.2.2}{Lemma\nobreakspace 17.2.2\null }, $D_{r_*}$ is collared in $A$ and $A$ shares with $F_{\mathrm{out}}$ the two-sided normal product collar around $\partial D_{r_*}$, so their partitions coincide on $\{r_*\leq r\leq r_b\}$ (including $\partial D_{r_*}$).
Let $S$ be a spatial-interior stratum of $A\|_{D_{r'_\lambda}}$.
If $S$ meets $\{r_*\leq r<r'_\lambda\}$, pick $x_0\in S\cap\{r_*\leq r<r'_\lambda\}$ and put $r_0=r(x_0)$.
If $r_0\leq r_b$, set $x_1=x_0$. If $r_0>r_b$, apply \lk{lemma.17.2.23}{Lemma\nobreakspace 17.2.23\null } to $\Col_r(\beta)|_q$ on $\{r_b\leq r\leq r_0\}$ to obtain $x_1\in S$ with $r(x_1)=r_b$.
If $r(x_1)=r_*$, take $y=x_1$. Otherwise apply \lk{lemma.17.2.23}{Lemma\nobreakspace 17.2.23\null } to $\Col_{h'}(\beta)|_{\samp_\lambda(q)}$ on the image of $\{r_*\leq r\leq r(x_1)\}$ under $x\mapsto x/\lambda$.
Scaling back gives $y\in S\cap\partial D_{r_*}$.
Letting $(J,\epsilon)\in\cF_n$ be the active face of $D_{r_*}$ at $y$, moving $y$ inward along $-\sum_{j\in J}\epsilon_j e_j$ by a sufficiently small positive distance stays in $S$ (\lk{section*.2057}{Lemma\nobreakspace 17.1.7\null \nobreakspace\textup{{\textup  {(i)}}\null }}) and enters $\operatorname{int}(D_{r_*})$.
In every case, $S\cap\operatorname{int}(D_{r_*})$ contains a spatial-interior stratum $S'$ of $A\|_{D_{r_*}}=f_*\operatorname{RAtom}^{\mathrm{pc}}(\partial f^*(F_{\mathrm{out}}\|_{D_{r_*}}),\delta'')$; because $\operatorname{RAtom}^{\mathrm{pc}}(\partial f^*(F_{\mathrm{out}}\|_{D_{r_*}}),\delta'')$ is an intrinsic normal cone on $D^n$ (\lk{lemma.15.2.32}{Lemma\nobreakspace 15.2.32\null }, \lk{section*.1785}{Theorem\nobreakspace 14.7.19\null \nobreakspace\textup{{\textup  {(iii)}}\null }}), \lk{theorem.14.7.19}{Theorem\nobreakspace 14.7.19\null } gives $0\in\overline{f^{-1}(S')}$, hence $o=f(0)\in\overline{S'}\subseteq\overline S$.

Identifying $D_{r'_\lambda}$ with $D^n$ via $x\mapsto x/r'_\lambda$ and applying \lk{theorem.14.7.19}{Theorem\nobreakspace 14.7.19\null } to both transverse nodes $A\|_{D_{r'_\lambda}}$ and $A_{\mathrm{rad}}\|_{D_{r'_\lambda}}$ yields face-preserving stratified PL isomorphisms
\[
  \psi_1\colon A\|_{D_{r'_\lambda}}\xrightarrow{\;\cong\;}\overline\Cone_{D_{r'_\lambda}}(E_\partial),
  \qquad
  \psi_{\mathrm{rad}}\colon A_{\mathrm{rad}}\|_{D_{r'_\lambda}}\xrightarrow{\;\cong\;}\overline\Cone_{D_{r'_\lambda}}(E_\partial),
\]
both equal to $\id_{\partial D_{r'_\lambda}}$ on $\partial D_{r'_\lambda}$.
Set $\psi=\psi_{\mathrm{rad}}^{-1}\circ\psi_1\colon A\|_{D_{r'_\lambda}}\xrightarrow{\cong}A_{\mathrm{rad}}\|_{D_{r'_\lambda}}$, and extend $\psi$ by $\id$ on $D^n\setminus\operatorname{int}(D_{r'_\lambda})$.
By \lk{lemma.17.2.24}{Lemma\nobreakspace 17.2.24\null }, the resulting map $\Psi\colon A\xrightarrow{\cong}A_{\mathrm{rad}}$ is a face-preserving stratified PL isomorphism equal to $\id$ on $D^n\setminus\operatorname{int}(D_{r'_\lambda})$.
\end{proof}

\needspace{12\baselineskip}
\begin{lemma}[Transport of cluster-admissibility]
\label{lem:emod-cluster-admissible-transport}
Let $n\geq1$, $a,k\geq0$, and $m\in(\Delta_{\inj}^{\op})^n$ with $m_i\geq1$ for every $1\leq i\leq n$, let $x\in\arrCl{n}{a}{k}{m}_0$, and write $R_x$, $F_x$, and $\operatorname{AtRep}(x)$ for $R_x(q)$, $F_q$, and $\operatorname{AtRep}_q(x)$ at the unique point $q\in\Delta^0$ (\lk{construction.17.2.21}{Construction\nobreakspace 17.2.21\null }, \lk{definition.17.2.22}{Definition\nobreakspace 17.2.22\null }).
\begin{enumerate}[label=\textup{(\roman*)}]
  \item\ilb{item:emod-cluster-admissible-transport-independence-replacement-radius}
    The set of cluster-admissible partitions of $x$ does not depend on the choice of $\delta'$ in \lk{construction.17.2.21}{Construction\nobreakspace 17.2.21\null }.
  \item\ilb{item:emod-cluster-admissible-transport-coordinatewise-homeomorphisms}
    Let $x'\in\arrCl{n}{a}{k}{m}_0$, and let $f=\prod_{i=1}^n f_i\colon R_x\xrightarrow{\cong}R_{x'}$ be a coordinatewise increasing PL homeomorphism such that $f$ maps the root grid of $x$ onto that of $x'$, $f_*F_x=F_{x'}$, and $B\mapsto f(B)$ is a bijection between the outer cluster boxes of $x$ and those of $x'$.
    Then $P$ is cluster-admissible for $x$ if and only if $f(P)$ is cluster-admissible for $x'$.
  \item\ilb{item:emod-cluster-admissible-transport-restriction-deletion-preserve-admissibility}
    Restricting a cluster-admissible partition to a full-dimensional root-grid block gives a cluster-admissible partition for the restricted array.
    Deleting internal separators of the root grid also preserves cluster-admissibility.
\end{enumerate}
\end{lemma}
\begin{proof}[prf:emod-cluster-admissible-transport]
\emph{Assertion~\lk{section*.2153}{\textup{{\textup  {(i)}}\null }}.}
On each outer cluster box, normalized affinely to $D^n$, the replaced families for two allowed values of $\delta'$ are intrinsic normal cones with equal boundary profile (\lk{lemma.15.2.32}{Lemma\nobreakspace 15.2.32\null }, \lk{lemma.14.7.18}{Lemma\nobreakspace 14.7.18\null }, \lk{section*.1785}{Theorem\nobreakspace 14.7.19\null \nobreakspace\textup{{\textup  {(iii)}}\null }}).
The box is collared in both families (\lk{lemma.17.2.2}{Lemma\nobreakspace 17.2.2\null }).
Applying \lk{lemma.17.2.25}{Lemma\nobreakspace 17.2.25\null } on each box and gluing with $\id$ by \lk{lemma.17.2.24}{Lemma\nobreakspace 17.2.24\null } yields a face-preserving stratified PL isomorphism of $R_x$ between the two replaced families equal to $\id$ outside the interiors of the outer cluster boxes.
The separators of a presenting tree as in \lk{section*.2142}{Definition\nobreakspace 17.2.22\null \nobreakspace\textup{{\textup  {(1)}}\null }} are disjoint from these boxes, so every box lies in one leaf.
The comparison fixes the separators and preserves each leaf, its vertex-free or intrinsic-cone type, and the number of clusters it contains (\lk{lemma.14.7.18}{Lemma\nobreakspace 14.7.18\null }).

\emph{Assertion~\lk{section*.2154}{\textup{{\textup  {(ii)}}\null }}.}
The families $f_*\operatorname{AtRep}(x)$ and $\operatorname{AtRep}(x')$ coincide outside the outer cluster boxes of $x'$.
On each such box, normalized affinely to $D^n$, their restrictions are intrinsic normal cones with equal boundary profile (\lk{section*.1651}{Lemma\nobreakspace 14.3.6\null \nobreakspace\textup{{\textup  {(i)}}\null }}, \lk{lemma.14.7.18}{Lemma\nobreakspace 14.7.18\null }).
The boxes are collared in both families (\lk{lemma.17.2.2}{Lemma\nobreakspace 17.2.2\null }, \lk{lemma.17.1.8}{Lemma\nobreakspace 17.1.8\null }).
Applying \lk{lemma.17.2.25}{Lemma\nobreakspace 17.2.25\null } on each box and gluing by \lk{lemma.17.2.24}{Lemma\nobreakspace 17.2.24\null } gives a face-preserving stratified PL isomorphism $f_*\operatorname{AtRep}(x)\xrightarrow{\cong}\operatorname{AtRep}(x')$ equal to $\id$ outside the interiors of these boxes.
Coordinate transport sends slicing trees to slicing trees and preserves dimensions and closures of their spatial-interior strata, so it preserves the separator condition of \lk{definition.14.7.5}{Definition\nobreakspace 14.7.5\null } and the leaf types of \lk{definition.14.7.12}{Definition\nobreakspace 14.7.12\null }.
Applying the comparison to the leaves of $f(P)$ proves the forward implication; applying it with $f^{-1}$ proves the reverse implication.

\emph{Assertion~\lk{section*.2155}{\textup{{\textup  {(iii)}}\null }}.}
Let $Q\subseteq R_x$ be a full-dimensional root-grid block.
Every outer cluster box is contained in the interior of one top grid cell, so it lies inside $Q$ or is disjoint from $Q$.
With one common allowed value of $\delta'$, atom replacement commutes with restriction to $Q$, refined by its faces: $\operatorname{AtRep}(x|_Q)=\operatorname{AtRep}(x)\|_Q$.
Clip a presenting tree of $P$ as in \lk{section*.2142}{Definition\nobreakspace 17.2.22\null \nobreakspace\textup{{\textup  {(1)}}\null }} to $Q$, discarding nodes with empty interior and contracting nodes with one surviving child (\lk{section*.1734}{Lemma\nobreakspace 14.6.6\null \nobreakspace\textup{{\textup  {(ii)}}\null }}).
Its separators are subsets of the original separators, so they are disjoint from the remaining cluster boxes, and they remain transverse by \lk{lemma.14.7.6}{Lemma\nobreakspace 14.7.6\null }.
Since $P$ refines the root grid, its surviving leaves lie in $Q$ and are unchanged, so their vertex-free or intrinsic-cone types are unchanged.
Finally, deleting an internal root separator changes neither $R_x$, $F_x$, nor the cluster replacements, and the same partition $P$ still refines the resulting root grid.
\end{proof}

\begin{notation}[Cluster arrays on the integer grid]
\label{not:emod-fixed-grid-cluster-arrays}
Let $n\geq1$, $a,k\geq0$, and $m\in(\Delta_{\inj}^{\op})^n$, put $R_m=\prod_{i=1}^n[0,m_i]$, and let $\sigma=(\sigma_1,\ldots,\sigma_n)$ be the standard chart tuple of \lk{notation.14.4.15}{Notation\nobreakspace 14.4.15\null }.
Write
\[
  \ArrCl{n}{a}{k}[m]^{\mathrm{fix}}\subseteq\arrCl{n}{a}{k}{m}
  \qquad\text{and}\qquad
  \ArrCl{n}{a}{k,\mathrm{adm}}[m]^{\mathrm{fix}}\subseteq\ArrCl{n}{a}{k,\mathrm{adm}}(m)
\]
for the fibres over the constant grid lists $(\sigma_i(0)<\cdots<\sigma_i(m_i))_{1\leq i\leq n}$ (\lk{definition.14.4.1}{Definition\nobreakspace 14.4.1\null }, \lk{definition.17.2.3}{Definition\nobreakspace 17.2.3\null }, \lk{definition.17.2.22}{Definition\nobreakspace 17.2.22\null }).
By pullback along $\sigma$, we write the cell families, clusters, replaced families, and slicing partitions of their simplices in integer coordinates, on $R_m$ with the integer grid $\cG_m$ (\lk{section*.1664}{Definition\nobreakspace 14.3.12\null \nobreakspace\textup{{\textup  {(2)}}\null }}).
\end{notation}

\begin{lemma}[Charted cluster arrays]
\label{lem:emod-charted-cluster-arrays}
Let $n\geq1$ and $a,k\geq0$, let $m\in(\Delta_{\inj}^{\op})^n$ with $m_i\geq1$ for every $1\leq i\leq n$, and put $\Phi_m=\prod_{i=1}^n\Chart_{m_i}$ (\lk{definition.14.4.1}{Definition\nobreakspace 14.4.1\null }).
\begin{enumerate}[label=\textup{(\roman*)}]
  \item\ilb{item:emod-charted-cluster-arrays-product}
    Pulling cell families and clusters back along root charts gives an isomorphism
    \[
      \arrCl{n}{a}{k}{m}\times_{\prod_{i=1}^n\operatorname{List}_{m_i}}\Phi_m
      \xrightarrow{\;\cong\;}\ArrCl{n}{a}{k}[m]^{\mathrm{fix}}\times\Phi_m,
      \qquad
      (x,\phi)\longmapsto(\phi^*x,\phi)
    \]
    (\lk{notation.17.2.30}{Notation\nobreakspace 17.2.30\null }).
  \item\ilb{item:emod-charted-cluster-arrays-admissible}
    For every $p$-simplex $(x,\phi)$ of its source and every $q\in\Delta^p$, a slicing partition $P$ of $R_m$ is cluster-admissible on $\phi^*x$ at $q$ if and only if $\phi(-,q)(P)$ is cluster-admissible on $x$ at $q$.
    In particular, the isomorphism of~\lk{section*.2157}{\textup{{\textup  {(i)}}\null }} restricts to an isomorphism
    \[
      \ArrCl{n}{a}{k,\mathrm{adm}}(m)\times_{\prod_{i=1}^n\operatorname{List}_{m_i}}\Phi_m
      \xrightarrow{\;\cong\;}\ArrCl{n}{a}{k,\mathrm{adm}}[m]^{\mathrm{fix}}\times\Phi_m.
    \]
  \item\ilb{item:emod-charted-cluster-arrays-projections}
    The maps
    \[
      \arrCl{n}{a}{k}{m}\longleftarrow\ArrCl{n}{a}{k}[m]^{\mathrm{fix}}\times\Phi_m\longrightarrow\ArrCl{n}{a}{k}[m]^{\mathrm{fix}}
    \]
    that forget the root chart and project to the first factor are trivial Kan fibrations, as are their restrictions to admissible arrays.
\end{enumerate}
\end{lemma}
\begin{proof}[prf:emod-charted-cluster-arrays]
\emph{Assertion~\lk{section*.2157}{\textup{{\textup  {(i)}}\null }}.}
On underlying moving arrays, the map is the isomorphism of \lk{section*.1695}{Proposition\nobreakspace 14.4.16\null \nobreakspace\textup{{\textup  {(i)}}\null }}.
A root chart and its inverse are jointly PL and strictly increasing in each coordinate.
Hence they carry box chains to box chains, and preserve containment in top grid cells and disjointness of outer boxes.
Let $\mathbf B$ be a cluster of $x$ with top grid cell $Q$, and let $\chi\in(\Chart_{k+1}^{\mathrm{box}})_p$ be a chart of $B_0\boxin\cdots\boxin B_k\boxin Q$ (\lk{construction.17.1.15}{Construction\nobreakspace 17.1.15\null }).
Then $\phi^{-1}\circ\chi$ is a chart of the chain $\phi^{-1}(\mathbf B)\boxin\phi^{-1}(Q)$, and both charts pull the families on $Q$ and $\phi^{-1}(Q)$ back to the same family on $D_{k+2}$.
So the two chains satisfy condition~\lk{section*.2120}{\textup{{\textup  {(3)}}\null }} of \lk{definition.17.2.3}{Definition\nobreakspace 17.2.3\null } simultaneously (\lk{definition.17.1.21}{Definition\nobreakspace 17.1.21\null }).
Therefore $(y,\phi)\mapsto(\phi_*y,\phi)$ is a well-defined inverse map.

\emph{Assertion~\lk{section*.2158}{\textup{{\textup  {(ii)}}\null }}.}
At $q$, the coordinatewise increasing PL homeomorphism $f=\phi(-,q)\circ\sigma^{-1}$ carries the root grid, cell families, and outer boxes of $\sigma_*(\phi^*x)$ to those of $x$.
It also carries the glued initial families to each other, because the gluing is determined by the collars and the connected components of the cell families (\lk{section*.1650}{Construction\nobreakspace 14.3.5\null \nobreakspace\textup{{\textup  {(2)}}\null }}).
The claim follows from \lk{section*.2154}{Lemma\nobreakspace 17.2.29\null \nobreakspace\textup{{\textup  {(ii)}}\null }} for~$f$.

\emph{Assertion~\lk{section*.2159}{\textup{{\textup  {(iii)}}\null }}.}
Under~\lk{section*.2157}{\textup{{\textup  {(i)}}\null }} and~\lk{section*.2158}{\textup{{\textup  {(ii)}}\null }}, the first map is a pullback of $\Phi_m\to\prod_{i=1}^n\operatorname{List}_{m_i}$, and the second is a pullback of $\Phi_m\to\Delta^0$.
Both are trivial Kan fibrations by \lk{section*.1674}{Lemma\nobreakspace 14.4.3\null \nobreakspace\textup{{\textup  {(iii)}}\null }}.
\end{proof}

\begin{lemma}[Cluster arrays are levelwise Kan]
\label{lem:emod-cluster-arrays-kan}
Let $n\geq1$, $a,k\geq0$, and $m\in(\Delta_{\inj}^{\op})^n$.
Both $\arrCl{n}{a}{k}{m}$ and $\ArrCl{n}{a}{k,\mathrm{adm}}(m)$, as well as their fixed-grid fibres $\ArrCl{n}{a}{k}[m]^{\mathrm{fix}}$ and $\ArrCl{n}{a}{k,\mathrm{adm}}[m]^{\mathrm{fix}}$ (\lk{notation.17.2.30}{Notation\nobreakspace 17.2.30\null }), are Kan complexes.
\end{lemma}
\begin{proof}[prf:emod-cluster-arrays-kan]
\emph{Step~1: it suffices to fill horns in the fixed-grid fibres when every $m_i\geq1$.}
If some $m_i=0$, every grid cell has a singleton factor and contains no box, so every cluster set is empty.
Then both moving complexes equal $\Mov^{\geq0}_{n,a}(m)$ (\lk{section*.2145}{Definition\nobreakspace 17.2.22\null \nobreakspace\textup{{\textup  {(2)}}\null }}), which is Kan by \lk{proposition.14.4.16}{Proposition\nobreakspace 14.4.16\null }.
Both fixed-grid fibres equal $\Grid^{\geq0}_{n,a}(m)$ (\lk{section*.1695}{Proposition\nobreakspace 14.4.16\null \nobreakspace\textup{{\textup  {(i)}}\null }}), which is Kan by \lk{lemma.14.3.14}{Lemma\nobreakspace 14.3.14\null }.

Assume now that every $m_i\geq1$.
A horn in $\arrCl{n}{a}{k}{m}$ lifts to $\ArrCl{n}{a}{k}[m]^{\mathrm{fix}}\times\Phi_m$ along the trivial Kan fibration of \lk{section*.2159}{Lemma\nobreakspace 17.2.31\null \nobreakspace\textup{{\textup  {(iii)}}\null }}, and $\Phi_m$ is Kan (\lk{section*.1674}{Lemma\nobreakspace 14.4.3\null \nobreakspace\textup{{\textup  {(iii)}}\null }}).
The same holds for admissible arrays.
It therefore suffices to fill horns in the two fixed-grid fibres.

\emph{Step~2: the horn retraction fills the cell families and clusters.}
Let $\Lambda_i^p\to\ArrCl{n}{a}{k}[m]^{\mathrm{fix}}$ be a horn with $p\geq1$, put $K=\abs{\Lambda_i^p}$, and let $\operatorname{ret}\colon\Delta^p\to K$ be the retraction of \lk{construction.13.11.3}{Construction\nobreakspace 13.11.3\null }.
For every grid cell $I\in\operatorname{Box}(m)$, fill the horn of normal families $E_I$ on $I$ by $E_I^{\operatorname{ret}}=(\id\times\operatorname{ret})^*E_I$ (\lk{section*.1581}{Lemma\nobreakspace 13.11.10\null \nobreakspace\textup{{\textup  {(i)}}\null }}).
These fillers commute with collar profiles and define a $p$-simplex of $\Grid^{\geq0}_{n,a}(m)$.

Every facet of the horn contains the vertex $e_i$.
Restriction to $e_i$ is a bijection from the clusters on a facet onto the clusters at $e_i$, because distinct outer boxes are disjoint.
Clusters on two facets with the same restriction to $e_i$ therefore agree on the intersection of these facets.
Thus the clusters glue to box chains $\mathbf B_K$ over $K$ with PL endpoints, each inside one top grid cell.
Put $\mathbf B^{\operatorname{ret}}(q)=\mathbf B_K(\operatorname{ret}(q))$ for $q\in\Delta^p$.
Nesting, containment in the top grid cell, and disjointness of the outer boxes hold at $q$ because they hold at $\operatorname{ret}(q)$.

\emph{Step~3: the filled clusters are collared.}
Let $\mathbf B^{\operatorname{ret}}=(B_0\boxin\cdots\boxin B_k)$ be one of these chains, inside the top grid cell $Q$.
Since $E_Q^{\operatorname{ret}}$ is normal, $((Q),E_Q^{\operatorname{ret}})\in(\sNest_{a,0})_p$.
By \lk{section*.2088}{Lemma\nobreakspace 17.1.29\null \nobreakspace\textup{{\textup  {(i)}}\null }}, the boxes of $\mathbf B_K$ have uniform inner collars in $E_Q$ over each facet of the horn.
Let $\eta>0$ be a common width for all facets.
At fixed directed and external parameters, a collar segment of $B_r(q)$ of width $\eta$ is also a collar segment of $B_r(\operatorname{ret}(q))$, which lies in one member of $E_Q$.
Since the segment is connected, it lies in one member of $E_Q^{\operatorname{ret}}$ (\lk{definition.13.2.9}{Definition\nobreakspace 13.2.9\null }).
So $B_0,\ldots,B_k$ are fibrewise collared in $E_Q^{\operatorname{ret}}$ with width $\eta$ (\lk{definition.17.1.17}{Definition\nobreakspace 17.1.17\null }).
The converse direction of \lk{section*.2088}{Lemma\nobreakspace 17.1.29\null \nobreakspace\textup{{\textup  {(i)}}\null }} gives
\[
  \bigl((B_0\boxin\cdots\boxin B_k\boxin Q),\,E_Q^{\operatorname{ret}}\bigr)\in(\sNest_{a,k+1})_p.
\]
The families $E_I^{\operatorname{ret}}$ and chains $\mathbf B^{\operatorname{ret}}$ thus form a $p$-simplex of $\ArrCl{n}{a}{k}[m]^{\mathrm{fix}}$.
It extends the horn because $\operatorname{ret}|_K=\id_K$.

\emph{Step~4: fillers of admissible horns are admissible.}
For every $q\in\Delta^p$, the filler at $q$ equals the horn at $\operatorname{ret}(q)$ (\lk{section*.1381}{Lemma\nobreakspace 13.3.3\null \nobreakspace\textup{{\textup  {(i)}}\null }}).
Both therefore have the same replaced families and the same cluster-admissible partitions (\lk{construction.17.2.21}{Construction\nobreakspace 17.2.21\null }, \lk{section*.2142}{Definition\nobreakspace 17.2.22\null \nobreakspace\textup{{\textup  {(1)}}\null }}).
Since admissibility is a condition at each $q\in\Delta^p$, the filler lies in $\ArrCl{n}{a}{k,\mathrm{adm}}[m]^{\mathrm{fix}}$ whenever the horn does.
\end{proof}

\begin{lemma}[Admissible cluster arrays form an equivalent subfunctor]
\label{lem:emod-cluster-shrinking}
Let $n\geq1$ and $a,k\geq0$.
Then $\ArrCl{n}{a}{k,\mathrm{adm}}$ (\lk{definition.17.2.22}{Definition\nobreakspace 17.2.22\null }) is a $(\Delta_{\inj}^{\op})^n$-subfunctor of $\ArrCl{n}{a}{k}$ containing $\Mov^{\geq0}_{n,a}$ and $\sNest^{\mathrm{atom},I}_{a,k+1}$ (\lk{definition.17.2.11}{Definition\nobreakspace 17.2.11\null }), and for every $m\in(\Delta_{\inj}^{\op})^n$ the inclusion
\[
  \ArrCl{n}{a}{k,\mathrm{adm}}(m)\xrightarrow{\ \simeq\ }\arrCl{n}{a}{k}{m}
\]
is a weak equivalence.
\end{lemma}
\begin{proof}[prf:emod-cluster-shrinking]
\emph{Step~1: $\ArrCl{n}{a}{k,\mathrm{adm}}$ is a subfunctor containing $\Mov^{\geq0}_{n,a}$ and $\sNest^{\mathrm{atom},I}_{a,k+1}$.}
By \lk{lemma.17.2.29}{Lemma\nobreakspace 17.2.29\null }\lk{section*.2153}{\textup{{\textup  {(i)}}\null }},\lk{section*.2155}{\textup{{\textup  {(iii)}}\null }}, cluster-admissibility does not depend on $\delta'$ and is preserved by root-block restrictions and deletion of internal root separators.
External operators preserve the defining condition at every fibre $q$, so $\ArrCl{n}{a}{k,\mathrm{adm}}$ is a $(\Delta_{\inj}^{\op})^n$-subfunctor.
It contains $\Mov^{\geq0}_{n,a}$: in each top root cell, choose a complete transverse slicing partition by \lk{section*.1799}{Lemma\nobreakspace 14.8.5\null \nobreakspace\textup{{\textup  {(i)}}\null }} and graft these onto the root grid.
It contains $\sNest^{\mathrm{atom},I}_{a,k+1}\subseteq(\arrCl{n}{a}{k}{1^n})^{(1)}$ (\lk{lemma.17.2.9}{Lemma\nobreakspace 17.2.9\null }) because the uncut partition $\{R_x(q)\}$ is admissible, by coordinate transport from its defining box chart (\lk{section*.2154}{Lemma\nobreakspace 17.2.29\null \nobreakspace\textup{{\textup  {(ii)}}\null }}).

It remains to prove the weak equivalence.
If some $m_i=0$, the inclusion is $\id$.
Fix $m\in(\Delta_{\inj}^{\op})^n$ with $m_i\geq1$ for every $1\leq i\leq n$.

\emph{Step~2: it suffices to deform a fixed-grid simplex with admissible boundary into the admissible subcomplex while its boundary stays admissible.}
By \lk{section*.2159}{Lemma\nobreakspace 17.2.31\null \nobreakspace\textup{{\textup  {(iii)}}\null }}, forgetting root charts and projecting to the fixed grid reduce the claim to the inclusion $\ArrCl{n}{a}{k,\mathrm{adm}}[m]^{\mathrm{fix}}\to\ArrCl{n}{a}{k}[m]^{\mathrm{fix}}$ of complexes on $R_m=\prod_{i=1}^n[0,m_i]$ (\lk{notation.17.2.30}{Notation\nobreakspace 17.2.30\null }).
Both are Kan complexes by \lk{lemma.17.2.32}{Lemma\nobreakspace 17.2.32\null }.
By the Kan case of \lk{lemma.14.1.4}{Lemma\nobreakspace 14.1.4\null }, it suffices to deform every $x\in\ArrCl{n}{a}{k}[m]^{\mathrm{fix}}_p$ with boundary in $\ArrCl{n}{a}{k,\mathrm{adm}}[m]^{\mathrm{fix}}$ into $\ArrCl{n}{a}{k,\mathrm{adm}}[m]^{\mathrm{fix}}$ while its boundary stays admissible.

Let $E$ be the normal family on $R_m$ obtained by gluing the root-cell families of $x$ and forgetting their internal grid faces (\lk{section*.1653}{Lemma\nobreakspace 14.3.6\null \nobreakspace\textup{{\textup  {(iii)}}\null }}).
For each cluster $\mathbf B\in\mathcal K$ of $x$, choose a chart $\phi^{(\mathbf B)}\in(\Chart_k^{\mathrm{box}})_p$ lifting $\mathbf B$ (\lk{lemma.17.1.26}{Lemma\nobreakspace 17.1.26\null }).
Rescale it to $\bar\phi^{(\mathbf B)}(y,q)=\phi^{(\mathbf B)}((k+1)y,q)$ on $D^n\times\Delta^p$, which sends $D_{(j+1)/(k+1)}$ to $B_j$, and set $E^{(\mathbf B)}=(\bar\phi^{(\mathbf B)})^*(E\|_{B_k})\in\Norm_{n,a}(\Delta^p)$ on $D^n$.
Pick a uniform $\delta'\in(0,\frac{1}{16(k+1)})$ such that $8\delta'$ is a common collar width of $E^{(\mathbf B)}$ and of all face families of $\partial E^{(\mathbf B)}$ for every $\mathbf B\in\mathcal K$, and such that for $k\geq1$ the cube $D_{k/(k+1)}$ and its collar lie in $\operatorname{int}(D_{1-4\delta'})$.
Then $E^{(\mathbf B)}=\Col_1(\partial E^{(\mathbf B)})$ on $\{r\geq1-4\delta'\}$ by \lk{section*.1937}{Lemma\nobreakspace 15.1.25\null \nobreakspace\textup{{\textup  {(ii)}}\null }}, with $r=\norm{x}_\infty$ (\lk{convention.15.1.1}{Convention\nobreakspace 15.1.1\null }).
Set $\rho_j=(j+1)/(k+1)$ for $0\leq j<k$, and set $\rho_k=1-\tfrac72\delta'$.

\emph{Step~3: there are $\varepsilon\in(0,1/4)$ and finitely many partitions $P_\alpha$ whose separators avoid $\bar\phi^{(\mathbf B)}(D_\varepsilon,q)$.}
Put $S^{\mathrm{rad}}=\operatorname{AtRep}_{\delta'}(e_0^*E;\bar\phi)\in\Norm_{n,0}(\Delta^p)$ on $R_m$ (\lk{construction.17.2.1}{Construction\nobreakspace 17.2.1\null }, \lk{lemma.17.2.2}{Lemma\nobreakspace 17.2.2\null }).
Here each replacement atom is $\operatorname{RAtom}^{\mathrm{pc}}(\partial e_0^*E^{(\mathbf B)},\delta')=\operatorname{ch}_{\Rad\to\Norm}(\operatorname{RAtom}(\partial e_0^*E^{(\mathbf B)}),\delta'/2)$ (\lk{definition.15.2.31}{Definition\nobreakspace 15.2.31\null }, \lk{lemma.15.2.32}{Lemma\nobreakspace 15.2.32\null }, \lk{lemma.15.1.31}{Lemma\nobreakspace 15.1.31\null }).
As in Step~1, grafting complete transverse partitions of the top cells onto the root grid gives complete transverse partitions of $S^{\mathrm{rad}}|_q$ refining $\cG_m$.
Each cluster centre $o_{\mathbf B}(q)=\bar\phi^{(\mathbf B)}(0,q)$ is a $0$-stratum of $S^{\mathrm{rad}}|_q$, so the separators of such partitions avoid all $o_{\mathbf B}(q)$.
By openness of validity domains (\lk{proposition.14.8.6}{Proposition\nobreakspace 14.8.6\null }) and compactness of $\Delta^p$, cover $\Delta^p$ by finitely many compact sets $C_\alpha$, each in the validity domain of a partition $P_\alpha$ refining $\cG_m$ whose separators stay bounded away from all $o_{\mathbf B}(q)$.
Choose $\varepsilon\in(0,1/4)$ such that, for every $\alpha$, every $q\in C_\alpha$, and every $\mathbf B\in\mathcal K$, the box $\bar\phi^{(\mathbf B)}(D_\varepsilon,q)$ is disjoint from all separators of $P_\alpha$.
We deform $x$ in $\ArrCl{n}{a}{k}[m]^{\mathrm{fix}}$ in two steps supported inside $\bigcup_{\mathbf B\in\mathcal K}\bar\phi^{(\mathbf B)}(D^n)$.

\emph{Step~4: the outer box slides inward and its collar becomes radial.}
For $s\in[0,1]$, replace $B_k(q)$ by $\bar\phi^{(\mathbf B)}(D_{(1-s)+s\rho_k},q)$, keeping $E$ and $B_0,\ldots,B_{k-1}$ fixed.
Next consider the PL radius function on $[1-4\delta',1]\times[0,1]_s$
\[
  h_s(r)=\max\Bigl\{1-s,\;\min\bigl\{1,\,r+3(1-2\delta'-r)_+\bigr\},\;\max\bigl\{r,\,1-2(1-\delta'/2-r)_+\bigr\}\Bigr\}.
\]
It satisfies $r\leq h_s(r)\leq1$ and $h_0(r)=1$, equals $1$ on $[1-4\delta',1-3\delta']\cup[1-\delta'/2,1]$, and satisfies $h_1(r)=r$ on $[1-2\delta',1-\delta']$.
The family $E^{(\mathbf B)}\times[0,1]_s$ equals $\Col_1(\partial E^{(\mathbf B)})$ on $\{r\geq1-4\delta'\}$ by \lk{section*.1937}{Lemma\nobreakspace 15.1.25\null \nobreakspace\textup{{\textup  {(ii)}}\null }} with parameter polytope $[0,1]_s$.
Apply the collar trivialization $\Theta_{h_s,1}$ of \lk{notation.15.1.29}{Notation\nobreakspace 15.1.29\null } and \lk{lemma.15.1.28}{Lemma\nobreakspace 15.1.28\null } (with parameters $\beta'=1-8\delta'<\beta=1-6\delta'<r_0=1-4\delta'$) to $E^{(\mathbf B)}\times[0,1]_s$ on $\{r\geq1-4\delta'\}$, and glue by $\id$ on $\{r\leq1-4\delta'\}$.
By \lk{lemma.15.1.28}{Lemma\nobreakspace 15.1.28\null }, \lk{lemma.15.1.30}{Lemma\nobreakspace 15.1.30\null }, \lk{lemma.15.1.31}{Lemma\nobreakspace 15.1.31\null }, and \lk{section*.1383}{Lemma\nobreakspace 13.3.3\null \nobreakspace\textup{{\textup  {(iii)}}\null }}, this replaces $E^{(\mathbf B)}|_{\{r\geq1-4\delta'\}}$ by $\Col_{h_s}(\partial E^{(\mathbf B)})$ and gives a homotopy in $\Norm_{n,a}(\Delta^p\times[0,1]_s)$ starting at $E^{(\mathbf B)}$, fixed on $\{r\leq1-3\delta'\}\cup\{r\geq1-\delta'/2\}$, and ending at a family $E^{(\mathbf B,1)}$ equal to $\Col_r(\partial E^{(\mathbf B)})$ on $\{1-2\delta'\leq r\leq1-\delta'\}$.

\emph{Step~5: the clusters shrink to radius $\varepsilon$.}
Define the PL radius function $h'(r)=\min\{1,\,r+3(1-2\delta'-r)_+\}$ on $[1-4\delta',1]$, and form $\widehat E^{(\mathbf B)}$ on $D^n$ by replacing $E^{(\mathbf B)}|_{\{r\geq1-4\delta'\}}$ with $\Col_{h'}(\partial E^{(\mathbf B)})$.
By \lk{lemma.15.1.28}{Lemma\nobreakspace 15.1.28\null }, \lk{lemma.15.1.30}{Lemma\nobreakspace 15.1.30\null }, and \lk{lemma.15.1.31}{Lemma\nobreakspace 15.1.31\null }, $\widehat E^{(\mathbf B)}\in\Rad_{n,a}(\Delta^p)$, agreeing with $E^{(\mathbf B,1)}$ on $\{r\leq1-\delta'\}$ and with $\Col_r(\partial E^{(\mathbf B)})$ on $\{r\geq1-2\delta'\}$.
Put $\lambda(s)=(1-s)+s\varepsilon\in[\varepsilon,1]$, and form the positive-mass radial shrinking $(\widehat E^{(\mathbf B)})^{[\lambda]}\in\Rad_{n,a}(\Delta^p\times[0,1]_s)$ (\lk{lemma.17.2.19}{Lemma\nobreakspace 17.2.19\null }).
On $\{1-2\delta'\leq r\leq1\}$, \lk{section*.1258}{Lemma\nobreakspace 11.1.33\null \nobreakspace\textup{{\textup  {(i)}}\null }} and \lk{section*.1261}{Lemma\nobreakspace 11.1.33\null \nobreakspace\textup{{\textup  {(iv)}}\null }} give $(\widehat E^{(\mathbf B)})^{[\lambda]}=\Col_r(\partial E^{(\mathbf B)})\times[0,1]_s$, which agrees with $E^{(\mathbf B,1)}\times[0,1]_s$ on $\{1-2\delta'\leq r\leq1-\delta'\}$.
Gluing along $\{r=1-\tfrac32\delta'\}$ by \lk{lemma.13.3.6}{Lemma\nobreakspace 13.3.6\null } gives $\mathcal E^{(\mathbf B)}\in\Norm_{n,a}(\Delta^p\times[0,1]_s)$ starting at $E^{(\mathbf B,1)}$ and fixed on $\{r\geq1-\delta'/2\}$ (\lk{section*.1259}{Lemma\nobreakspace 11.1.33\null \nobreakspace\textup{{\textup  {(ii)}}\null }}, \lk{lemma.15.1.31}{Lemma\nobreakspace 15.1.31\null }).
Scaling the spatial coordinate $y$ by $\lambda(s)^{-1}$, independently of $(T,q)$, pulls the collars of $D_{\rho_0},\ldots,D_{\rho_k}$ back to collars of $D_{\lambda(s)\rho_0}\boxin\cdots\boxin D_{\lambda(s)\rho_k}$.
Their $\bar\phi^{(\mathbf B)}$-images have jointly PL endpoints and define a homotopy $x_s$ in $\ArrCl{n}{a}{k}[m]^{\mathrm{fix}}$ (\lk{lemma.17.1.26}{Lemma\nobreakspace 17.1.26\null }, \lk{section*.1651}{Lemma\nobreakspace 14.3.6\null \nobreakspace\textup{{\textup  {(i)}}\null }}).

\emph{Step~6: $\operatorname{AtRep}_q(x_s)$ is isomorphic to $S^{\mathrm{rad}}|_q$ inside each cluster.}
Fix $q\in\Delta^p$ and $\mathbf B\in\mathcal K$, put $\beta=\partial e_0^*E^{(\mathbf B)}\in\ProfOp_{n,0,p}$, and write $B_{k,\mathrm{orig}}(q)=\bar\phi^{(\mathbf B)}(D^n,q)$ for the initial outer box of $\mathbf B$.
In chart coordinates via $\bar\phi^{(\mathbf B)}(-,q)\colon D^n\xrightarrow{\cong}B_{k,\mathrm{orig}}(q)$, the restriction $(S^{\mathrm{rad}}|_q)\|_{B_{k,\mathrm{orig}}(q)}$ pulls back to $A_{\mathrm{rad}}=\operatorname{RAtom}^{\mathrm{pc}}(\beta,\delta')|_q$.
At each parameter $s\in[0,1]$ along Steps~4 and~5, let $r_*\in(0,1]$ be the current radius of the outer box $B_{k,s}(q)=\bar\phi^{(\mathbf B)}(D_{r_*},q)$, let $a_{s,q}\colon D^n\xrightarrow{\cong}B_{k,s}(q)$ be its coordinatewise affine identification, and set $f=(\bar\phi^{(\mathbf B)}(-,q))^{-1}\circ a_{s,q}\colon D^n\xrightarrow{\cong}D_{r_*}$.
Pulling $\operatorname{AtRep}_q(x_s)\|_{B_{k,\mathrm{orig}}(q)}$ back along $\bar\phi^{(\mathbf B)}(-,q)$ yields the family $A$ of \lk{hypothesis.17.2.26}{Hypothesis\nobreakspace 17.2.26\null } formed from the fibre $F_{\mathrm{out}}$ at $(e_0,q)$ of the deformed family in $D^n$.
In Step~4, $F_{\mathrm{out}}$ satisfies \lk{section*.2149}{Hypothesis\nobreakspace 17.2.26\null \nobreakspace\textup{{\textup  {(1)}}\null }} with $h=1$ during the inward slide ($r_*\in[\rho_k,1]$) and with $h=h_s$ during the collar deformation ($r_*=\rho_k$) (\lk{lemma.15.1.31}{Lemma\nobreakspace 15.1.31\null }).
In Step~5, put $\lambda=\lambda(s)$ and $F_{\mathrm{out}}=(e_0^*\mathcal E^{(\mathbf B)})|_{q,s}$.
On $\{1-2\delta'\leq r\leq1\}$, $h_1=\check h_{\delta'/2}$ gives $F_{\mathrm{out}}=\Col_{\check h_{\delta'/2}}(\beta)|_q$; on $\{\lambda(1-2\delta')<r\leq1-\delta'\}$, \lk{section*.2137}{Construction\nobreakspace 17.2.18\null \nobreakspace\textup{{\textup  {(2)}}\null }} and \lk{lemma.15.1.31}{Lemma\nobreakspace 15.1.31\null } give $F_{\mathrm{out}}=\Col_r(\beta)|_q$; and on $\{r_*\leq r<\min(\lambda,1-\delta')\}$, because $\Trunc_\lambda(e_0)/\lambda=e_0$, \lk{section*.2136}{Construction\nobreakspace 17.2.18\null \nobreakspace\textup{{\textup  {(1)}}\null }} at $T=e_0$ implies $(x\mapsto x/\lambda)_*F_{\mathrm{out}}=\Col_{h'}(\beta)|_{\{\rho_k\leq r<\min(1,(1-\delta')/\lambda)\},\samp_\lambda(q)}$.
Hence $F_{\mathrm{out}}$ satisfies \lk{section*.2150}{Hypothesis\nobreakspace 17.2.26\null \nobreakspace\textup{{\textup  {(2)}}\null }} with $\lambda$ and $h'$.
By \lk{lemma.17.2.27}{Lemma\nobreakspace 17.2.27\null }, throughout Steps~4 and~5 there exists a face-preserving stratified PL isomorphism $A\xrightarrow{\cong}A_{\mathrm{rad}}$ equal to $\id_{\partial D^n}$ on $\partial D^n$.
At $s=1$ in Step~5, where $\lambda(1)=\varepsilon<1/4$, \lk{lemma.17.2.28}{Lemma\nobreakspace 17.2.28\null } shows that $A=A_{\mathrm{rad}}$ on $D^n\setminus\operatorname{int}(D_\varepsilon)$ and gives a face-preserving stratified PL isomorphism $A\xrightarrow{\cong}A_{\mathrm{rad}}$ equal to $\id$ on $D^n\setminus\operatorname{int}(D_\varepsilon)$.

\emph{Step~7: the deformation ends in $\ArrCl{n}{a}{k,\mathrm{adm}}[m]^{\mathrm{fix}}$ and keeps the boundary admissible.}
For $q\in\Delta^p$, the original outer boxes $B_{k,\mathrm{orig}}(q)$, $\mathbf B\in\mathcal K$, are pairwise disjoint.
They are collared in $S^{\mathrm{rad}}|_q$ and in $\operatorname{AtRep}_q(x_0)$ by \lk{lemma.17.2.2}{Lemma\nobreakspace 17.2.2\null }.
They are also collared in $\operatorname{AtRep}_q(x_s)$ at every later parameter of Steps~4 and~5, because the deformation is fixed near their boundaries and the current outer boxes lie in their interiors.
So \lk{lemma.17.2.24}{Lemma\nobreakspace 17.2.24\null } applies to $\operatorname{AtRep}_q(x_s)$ and $S^{\mathrm{rad}}|_q$ on the boxes $B_{k,\mathrm{orig}}(q)$.

At $s=1$ in Step~5, push the endpoint comparison of Step~6 forward along $\bar\phi^{(\mathbf B)}(-,q)$ for every $\mathbf B\in\mathcal K$ and glue by \lk{lemma.17.2.24}{Lemma\nobreakspace 17.2.24\null }.
This gives a face-preserving stratified PL isomorphism $\operatorname{AtRep}_q(x_1)\cong S^{\mathrm{rad}}|_q$ equal to $\id$ outside $\bigcup_{\mathbf B}\operatorname{int}(\bar\phi^{(\mathbf B)}(D_\varepsilon,q))$, where the two families are equal.
Let $q\in C_\alpha$.
Every separator of $P_\alpha$ is disjoint from $\bigcup_{\mathbf B}\bar\phi^{(\mathbf B)}(D_\varepsilon,q)$, so $P_\alpha$ is transverse for $\operatorname{AtRep}_q(x_1)$ and the isomorphism preserves every leaf $C\in P_\alpha$.
Every leaf is therefore vertex-free on $\operatorname{AtRep}_q(x_1)$ or an intrinsic normal cone (\lk{lemma.14.7.18}{Lemma\nobreakspace 14.7.18\null }).
Each outer box of $x_1$ contributes an interior vertex to its leaf (\lk{lemma.15.2.32}{Lemma\nobreakspace 15.2.32\null }), so vertex-free leaves contain no outer box and the others contain at most one.
Hence $P_\alpha$ is cluster-admissible on $x_1$ at every $q\in C_\alpha$, and $x_1\in\ArrCl{n}{a}{k,\mathrm{adm}}[m]^{\mathrm{fix}}_p$.

Over $\partial\Delta^p$, throughout Steps~4 and~5, Step~6 and \lk{lemma.17.2.24}{Lemma\nobreakspace 17.2.24\null } on the boxes $B_{k,\mathrm{orig}}(q)$ yield face-preserving stratified PL isomorphisms $\operatorname{AtRep}_q(x_s)\cong S^{\mathrm{rad}}|_q\cong\operatorname{AtRep}_q(x_0)$ equal to $\id$ outside $\bigcup_{\mathbf B}\operatorname{int}(B_{k,\mathrm{orig}}(q))$.
So every partition that is cluster-admissible on $x_0$ at $q$ remains cluster-admissible on $x_s$.
By \lk{lemma.14.1.4}{Lemma\nobreakspace 14.1.4\null }, $\ArrCl{n}{a}{k,\mathrm{adm}}[m]^{\mathrm{fix}}\to\ArrCl{n}{a}{k}[m]^{\mathrm{fix}}$ is a weak equivalence.
\end{proof}

\begin{proposition}[Cluster arrays are Segal]
\label{prop:emod-cluster-arrays-segal}
For $n\geq1$, $a\geq0$, and $k\geq-1$, $\ArrCl{n}{a}{k}\colon(\Delta_{\inj}^{\op})^n\to\sSet$ (\lk{lemma.17.2.5}{Lemma\nobreakspace 17.2.5\null }) satisfies the $n$-fold Segal condition, and the strict directional unit data of \lk{proposition.14.4.18}{Proposition\nobreakspace 14.4.18\null } restrict to it.
Hence it extends, uniquely up to contractible choice and functorially in $([a],[k])\in\Delta^{\op}\times\Delta_{+,\inj}^{\op}$, to a reduced $n$-fold Segal space, equal to $\ArrayR{n}_a$ for $k=-1$.
\end{proposition}
\begin{proof}[prf:emod-cluster-arrays-segal]
For $k=-1$, the functor $\ArrCl{n}{a}{-1}=\Mov^{\geq0}_{n,a}$ (\lk{definition.17.2.3}{Definition\nobreakspace 17.2.3\null }) extends to the reduced $n$-fold Segal space $\ArrayR{n}_a$ (\lk{construction.14.4.21}{Construction\nobreakspace 14.4.21\null }, \lk{section*.1707}{Proposition\nobreakspace 14.4.22\null \nobreakspace\textup{{\textup  {(i)}}\null }}).
Assume $k\geq0$.
When some $m_i=0$, we have $\arrCl{n}{a}{k}{m}=\Mov^{\geq0}_{n,a}(m)$, where the Segal condition is \lk{proposition.14.4.17}{Proposition\nobreakspace 14.4.17\null }.
Assume in Steps~1 to~3 that every $m_i\geq1$.

\emph{Step~1: cluster arrays are limits over the grid cells.}
A simplex of $\arrCl{n}{a}{k}{m}$ is uniquely determined by its restriction to the $1^n$-cells $Q$ of the grid, each carrying its own finite set $\mathcal K_Q$ of clusters and matching on lower-dimensional grid faces.
This yields the grid-limit isomorphism
\[
  \arrCl{n}{a}{k}{m}\;\cong\;\lim_{I\in\operatorname{Box}(m)}\arrCl{n}{a}{k}{\mathbf1_{J(I)}}
\]
along restriction to faces (\lk{definition.14.3.12}{Definition\nobreakspace 14.3.12\null }, \lk{notation.14.2.4}{Notation\nobreakspace 14.2.4\null }), with empty cluster sets on the cells $I$ with $J(I)\neq\varnothing$.
The fixed-grid fibre $\ArrCl{n}{a}{k}[m]^{\mathrm{fix}}$ (\lk{notation.17.2.30}{Notation\nobreakspace 17.2.30\null }) is the corresponding limit of fixed cells.

\emph{Step~2: the fixed-grid fibres satisfy the Segal condition.}
Identify each $1^n$-cell of the integer grid with $D^n$ (\lk{convention.14.3.3}{Convention\nobreakspace 14.3.3\null }).
We first show that boundary restriction $\ArrCl{n}{a}{k}[1^n]^{\mathrm{fix}}\to\ProfOp_{n,a}$ is a Kan fibration.
Given a horn and a prescribed boundary profile $B$, first fill the cluster data and the normal family by the horn retraction $\operatorname{ret}$, as in \lk{lemma.17.2.32}{Lemma\nobreakspace 17.2.32\null }.
Pull $B$ back along the relative PL homotopy from $\operatorname{ret}$ to $\id_{\Delta^p}$ (\lk{construction.13.11.3}{Construction\nobreakspace 13.11.3\null }).
The resulting path starts at the boundary of the retraction filler and is stationary over the horn, as in \lk{section*.1610}{Proposition\nobreakspace 13.11.20\null \nobreakspace\textup{{\textup  {(i)}}\null }}.
Choose the common collar width after taking the retraction filler, so that all its cluster boxes and their collars lie in the fixed central cube.
Normal boundary motion leaves these clusters and collars unchanged and is stationary over the horn (\lk{section*.1600}{Lemma\nobreakspace 13.11.17\null \nobreakspace\textup{{\textup  {(iii)}}\null }}, \lk{section*.1599}{Lemma\nobreakspace 13.11.17\null \nobreakspace\textup{{\textup  {(ii)}}\null }}).
Its endpoint is the required filler with boundary $B$.

The lower-face matching maps are Kan fibrations by \lk{lemma.14.3.14}{Lemma\nobreakspace 14.3.14\null }, so the matching-fibrant fixed-grid diagram computes its homotopy limit (\lk{theorem.13.1.3}{Theorem\nobreakspace 13.1.3\null }).
In each direction $i$, the two ends of a consecutive slab form a face-closed subdiagram, and restriction to them is a Kan fibration (\lk{section*.1361}{Theorem\nobreakspace 13.1.3\null \nobreakspace\textup{{\textup  {(ii)}}\null }}).
The strict limit over the direction-$i$ spine is therefore a homotopy limit.
By Step~1 it equals the fixed-grid fibre of the whole grid.

\emph{Step~3: the moving complexes satisfy the Segal condition.}
By \lk{lemma.17.2.31}{Lemma\nobreakspace 17.2.31\null }, adjoining root charts and projecting to the fixed grid relate $\arrCl{n}{a}{k}{m}$ to $\ArrCl{n}{a}{k}[m]^{\mathrm{fix}}$ by two trivial Kan fibrations.
On the ends of the slabs, which have a zero index and carry no clusters, the corresponding maps are trivial Kan fibrations by \lk{section*.1695}{Proposition\nobreakspace 14.4.16\null \nobreakspace\textup{{\textup  {(i)}}\null }}.
These maps commute with restriction to consecutive slabs, using the translated restricted charts as in \lk{proposition.14.4.17}{Proposition\nobreakspace 14.4.17\null }.
The Segal equivalence of Step~2 thus gives the Segal equivalence for moving grids.

\emph{Step~4: the directional unit data restrict to cluster arrays.}
Let $1\leq i\leq n$, and let $(Y^{(i)},\pi^{(i)},u_i,\sigma^{\mathrm l}_i,\sigma^{\mathrm r}_i)$ be the strict unit data of \lk{proposition.14.4.18}{Proposition\nobreakspace 14.4.18\null }, with the homotopies $H^{L,R}$, $V^{L,R}$, $T^{L,R}$ and the coordinate changes $\rho_t,\lambda_t$ in direction $x_i$ of \lk{construction.14.4.14}{Construction\nobreakspace 14.4.14\null }.
The degeneracy $u_i$ inserts an empty-cluster slab, $u_i(a_{\mathrm{grid}},E,\varnothing)=(u_i(a_{\mathrm{grid}},E),\varnothing)$.
Let $\sigma^{\mathrm l}_i$ and $\sigma^{\mathrm r}_i$ transport each cluster along $\rho$ and $\lambda$, let $H_s^L,T_s^L$ transport it along $\rho_{1-s}$, and let $H_s^R,T_s^R$ transport it along $\lambda_{1-s}$.
For every $s$, let $V_s^L$ and $V_s^R$ carry the cluster sets $\rho_*\mathcal K$ and $\lambda_*\mathcal K$.
The adjoined unit slabs carry no clusters.

The coordinate changes are increasing PL homeomorphisms in $x_i$, so they preserve nesting and containment in the cells.
They also preserve uniform collars, with a smaller width (\lk{lemma.17.1.8}{Lemma\nobreakspace 17.1.8\null }).
Since $c_s\leq\rho(a)$ and $d_s\geq\lambda(b)$, the slab restrictions in $V_s^L$ and $V_s^R$ remove only parts without clusters.
All transported chains therefore satisfy~\lk{section*.2120}{\textup{{\textup  {(3)}}\null }} of \lk{definition.17.2.3}{Definition\nobreakspace 17.2.3\null } by \lk{section*.2088}{Lemma\nobreakspace 17.1.29\null \nobreakspace\textup{{\textup  {(i)}}\null }}.
The endpoint equations and the commutation of units in distinct directions hold for the cluster sets by these formulas.

\emph{Step~5: the extension is reduced.}
By \lk{lemma.14.4.9}{Lemma\nobreakspace 14.4.9\null }, these data extend $\ArrCl{n}{a}{k}$, uniquely up to contractible choice and functorially in $([a],[k])\in\Delta^{\op}\times\Delta_{+,\inj}^{\op}$, to an $n$-fold Segal space.
When $m_i=0$, forgetting clusters is an equivalence onto the extension $\ArrayR{n}_a$ and commutes with the operators in the directions $j>i$.
These operators are equivalences on $\ArrayR{n}_a$ (\lk{section*.1707}{Proposition\nobreakspace 14.4.22\null \nobreakspace\textup{{\textup  {(i)}}\null }}).
The extension is therefore reduced.
\end{proof}

\begin{construction}[Cluster array spaces]
\label{con:emod-cluster-array-spaces}
Let $n\geq1$.
For $a\geq0$ and $k\geq-1$, write
\[
  \Array^{\mathrm{cl}}(\FlagR{n})[a,k]\in\Seg_n
\]
for the reduced $n$-fold Segal space extending $\ArrCl{n}{a}{k}$ provided by \lk{proposition.17.2.34}{Proposition\nobreakspace 17.2.34\null }.
\end{construction}

\begin{construction}[The cluster generator map]
\label{con:emod-cluster-generator-map}
Let $n\geq1$ and $a,k\geq0$.
The \emph{cluster generator map} $\gamma_{\mathrm{cl}}$ is the composite
\[
  \NestR{n}[a,k]
  \xrightarrow[\;\simeq\;]{\;\abs{u_k}\;}\abs{\sNest^{\mathrm{atom}}_{a,k+1}}
  \xleftarrow[\;\simeq\;]{\;\mathrm{incl}\;}\abs{\sNest^{\mathrm{atom},I}_{a,k+1}}
  \xrightarrow{\;\abs{\Theta^{-1}}\;}\abs{\arrCl{n}{a}{k}{1^n}}
  \simeq\Array^{\mathrm{cl}}(\FlagR{n})[a,k](1^n).
\]
The first two maps are the equivalences of \lk{lemma.17.2.17}{Lemma\nobreakspace 17.2.17\null }, $\Theta$ is the isomorphism of \lk{lemma.17.2.9}{Lemma\nobreakspace 17.2.9\null }, and the last map is the comparison of \lk{construction.17.2.35}{Construction\nobreakspace 17.2.35\null }.
\end{construction}

\begin{lemma}[Forgetting clusters restricts to outer-box restriction]
\label{lem:emod-cluster-forget-outer-box}
Let $n\geq1$ and $a,k\geq0$.
The composite of the cluster generator map $\gamma_{\mathrm{cl}}$ (\lk{construction.17.2.36}{Construction\nobreakspace 17.2.36\null }) with the forgetful map $\Array^{\mathrm{cl}}(\FlagR{n})[a,k]\to\ArrayR{n}_a$ induced by $[-1]\to[k]$ is homotopic to outer-box restriction
\[
  \NestR{n}[a,k]\longrightarrow\NestR{n}[a,0]\simeq\PastR{n}_a\simeq\Map(c_n,\ArrayR{n}_a)
\]
(\lk{corollary.17.1.43}{Corollary\nobreakspace 17.1.43\null }, \lk{section*.1722}{Theorem\nobreakspace 14.5.11\null \nobreakspace\textup{{\textup  {(i)}}\null }}), naturally in $[a]\in\Delta^{\op}$.
In particular, its boundary is the boundary restriction $\partial_{\mathrm{cl}}\colon\NestR{n}[a,k]\to\partial\PastR{n}_a$ of \lk{notation.17.1.31}{Notation\nobreakspace 17.1.31\null }.
\end{lemma}
\begin{proof}[prf:emod-cluster-forget-outer-box]
\emph{Step~1: forgetting the cluster gives outer-box restriction in $\sNest_{a,0}$.}
Write $\rho_r\colon\sNest_{a,r}\to\sNest_{a,0}$ for restriction to the last box and its family, $\rho_r^I\colon\sNest^I_{a,r}\to\sNest^I_{a,0}$ for its restriction, and $I_r\colon\sNest^I_{a,r}\to\sNest_{a,r}$ for the inclusion, which is a weak equivalence (\lk{proposition.17.1.27}{Proposition\nobreakspace 17.1.27\null }).
Identify $\Mov^{\geq0}_{n,a}(1^n)$ with $\sNest^I_{a,0}$ by keeping the unique top grid cell and its family, which determine the grid and all face families (\lk{section*.1671}{Definition\nobreakspace 14.4.2\null \nobreakspace\textup{{\textup  {(2)}}\null }}, \lk{section*.2076}{Construction\nobreakspace 17.1.15\null \nobreakspace\textup{{\textup  {(3)}}\null }}).
Under $\Theta$, forgetting the cluster is then $\rho_{k+1}^I$ (\lk{section*.2123}{Construction\nobreakspace 17.2.4\null \nobreakspace\textup{{\textup  {(3)}}\null }}).
Both $\rho_{k+1}u_k$ and $d_0u_0\rho_k$ send $(\mathbf B,E)$ to $(B_k^{+1},\operatorname{ext}(E)\|_{B_k^{+1}})$ (\lk{construction.17.1.44}{Construction\nobreakspace 17.1.44\null }).
Since $I_0\rho_{k+1}^I=\rho_{k+1}I_{k+1}$, forgetting the cluster of $\gamma_{\mathrm{cl}}$ gives
\[
  \abs{\rho_{k+1}^I}\,\abs{I_{k+1}}^{-1}\abs{u_k}
  \simeq\abs{I_0}^{-1}\abs{\rho_{k+1}u_k}
  =\abs{I_0}^{-1}\abs{d_0u_0}\,\abs{\rho_k}
  \simeq\abs{I_0}^{-1}\abs{\rho_k}.
\]
The last homotopy is the collar shrinking $H_0\colon d_0u_0\simeq\id$ of \lk{lemma.17.1.48}{Lemma\nobreakspace 17.1.48\null }.
All maps and homotopies are natural in $[a]\in\Delta^{\op}$ (\lk{lemma.17.1.30}{Lemma\nobreakspace 17.1.30\null }, \lk{lemma.17.1.45}{Lemma\nobreakspace 17.1.45\null }).

\emph{Step~2: $\abs{I_0}^{-1}$ represents the equivalence $\NestR{n}[a,0]\simeq\PastR{n}_a\simeq\Map(c_n,\ArrayR{n}_a)$.}
Let $j\colon\Norm_{n,a}\to\sNest_{a,0}$ be the fixed-cube inclusion, and let $\sigma_*\colon\Norm_{n,a}\to\Mov^{\geq0}_{n,a}(1^n)$ be standard-chart transport (\lk{notation.14.4.15}{Notation\nobreakspace 14.4.15\null }).
By \lk{corollary.17.1.43}{Corollary\nobreakspace 17.1.43\null } and \lk{construction.14.4.21}{Construction\nobreakspace 14.4.21\null }, this equivalence is $\psi_n\abs{\sigma_*}\,\abs{j}^{-1}$.
So it suffices to construct a natural homotopy $j\simeq I_0\sigma_*$.
Transport along box charts gives a simplicial map
\[
  \Norm_{n,a}\times\Chart_0^{\mathrm{box}}\longrightarrow\sNest_{a,0},
  \qquad
  (F,\phi)\longmapsto\bigl(\phi(D^n),\,\phi_*F\bigr).
\]
It is natural in $[a]$ because a chart does not change the directed coordinate.
At the identity chart it is $j$, and at the affine chart $y\mapsto((y_i+1)/2)_{1\leq i\leq n}$ from $D^n$ onto $[0,1]^n$ it is $I_0\sigma_*$.
Since $\Chart_0^{\mathrm{box}}$ is a contractible Kan complex (\lk{lemma.17.1.26}{Lemma\nobreakspace 17.1.26\null }), it contains an edge between these two charts, and transport along this edge is the required homotopy.

\emph{Step~3: the boundary is $\partial_{\mathrm{cl}}$.}
On $\sNest^{\mathrm{fix}}_{a,k}$, the map $\rho_k$ rescales a family from $D_{k+1}$ to $D^n$ and transports it along the chart $y\mapsto(k+1)y$.
An edge of $\Chart_0^{\mathrm{box}}$ from this chart to the identity identifies $\abs{\rho_k}$ with the rescaling followed by $\abs{j}$.
By \lk{notation.17.1.31}{Notation\nobreakspace 17.1.31\null } and \lk{section*.1722}{Theorem\nobreakspace 14.5.11\null \nobreakspace\textup{{\textup  {(i)}}\null }}, the boundary of outer-box restriction is therefore $\partial_{\mathrm{cl}}$.
\end{proof}

\begin{lemma}[Lower part and generators of cluster arrays]
\label{lem:emod-cluster-generators}
Let $n\geq1$ and $a,k\geq0$, put $X=\Array^{\mathrm{cl}}(\FlagR{n})[a,k]$ (\lk{construction.17.2.35}{Construction\nobreakspace 17.2.35\null }) and $\cA_a=(\PastR{n}_a)_{\mathrm{atom}}$, and let $\partial\colon\cA_a\to\Map(\partial c_n,\ArrayR{n-1}_a)$ be the atomic boundary map of \lk{theorem.14.9.14}{Theorem\nobreakspace 14.9.14\null }.
\begin{enumerate}[label=\textup{(\roman*)}]
  \item\ilb{item:emod-cluster-generators-empty}
    Adjoining the empty cluster set defines a map $i_\varnothing\colon\ArrayR{n}_a\to X$ in $\Seg_n$.
    It is a section of the map that forgets clusters and is levelwise an equivalence onto a union of path components.
    It is an equivalence at every $m$ with some $m_i=0$.
  \item\ilb{item:emod-cluster-generators-lower}
    Let $X^{\geq1}\subseteq X$ be the image of $\ArrayR{n}^{\geq1}_a$ under $i_\varnothing$.
    Then $X^{\geq1}$ and the composite $N_n(\ArrayR{n-1}_a)\simeq\ArrayR{n}^{\geq1}_a\to X$ satisfy \lk{hypothesis.14.6.9}{Hypothesis\nobreakspace 14.6.9\null } with $B=\ArrayR{n-1}_a$, and $X^{\geq n-i+1}(1^n)=i_\varnothing(\ArrayR{n}^{\geq n-i+1}_a(1^n))$ for every $1\leq i\leq n$ (\lk{notation.14.6.17}{Notation\nobreakspace 14.6.17\null }).
  \item\ilb{item:emod-cluster-generators-components}
    The restriction of $i_\varnothing$ to $\cA_a\subseteq\ArrayR{n}_a(1^n)$ and the cluster generator map $\gamma_{\mathrm{cl}}$ (\lk{construction.17.2.36}{Construction\nobreakspace 17.2.36\null }) are equivalences onto unions $\cK_0$ and $\cK_1$ of path components of $X(1^n)$.
    These are represented by $\Mov^{\mathrm{cone}}_{n,a}$ with empty cluster sets (\lk{definition.14.7.13}{Definition\nobreakspace 14.7.13\null }) and by $\sNest^{\mathrm{atom},I}_{a,k+1}$ (\lk{definition.17.2.11}{Definition\nobreakspace 17.2.11\null }), respectively.
    The subspaces $X^{\geq1}(1^n)$, $\cK_0$, and $\cK_1$ are pairwise disjoint.
  \item\ilb{item:emod-cluster-generators-attaching}
    The attaching maps of $i_\varnothing|_{\cA_a}$ and $\gamma_{\mathrm{cl}}$ given by \lk{lemma.14.6.10}{Lemma\nobreakspace 14.6.10\null } are $\partial$ and the boundary restriction $\partial_{\mathrm{cl}}\colon\NestR{n}[a,k]\to\partial\PastR{n}_a\simeq\Map(\partial c_n,\ArrayR{n-1}_a)$ of \lk{notation.17.1.31}{Notation\nobreakspace 17.1.31\null }.
\end{enumerate}
\end{lemma}
\begin{proof}[prf:emod-cluster-generators]
\emph{Assertion~\lk{section*.2165}{\textup{{\textup  {(i)}}\null }}.}
Adjoining the empty cluster set and forgetting clusters commute with the grid operators (\lk{construction.17.2.4}{Construction\nobreakspace 17.2.4\null }) and with the directional unit data, which insert slabs without clusters (\lk{proposition.17.2.34}{Proposition\nobreakspace 17.2.34\null }).
By \lk{section*.1693}{Lemma\nobreakspace 14.4.9\null \nobreakspace\textup{{\textup  {(iii)}}\null }}, they extend to maps $\ArrayR{n}_a\to X\to\ArrayR{n}_a$ in $\Seg_n$ with composite homotopic to $\id$.
The first map is levelwise an equivalence onto a union of path components by \lk{lemma.17.2.8}{Lemma\nobreakspace 17.2.8\null }.
If some $m_i=0$, every cluster set is empty.

\emph{Assertion~\lk{section*.2166}{\textup{{\textup  {(ii)}}\null }}.}
The category $\ArrayR{n-1}_a$ is free by \lk{theorem.14.9.14}{Theorem\nobreakspace 14.9.14\null }, and there are equivalences
\[
  N_n(\ArrayR{n-1}_a)\simeq\operatorname{Low}(\ArrayR{n}_a)\simeq\ArrayR{n}^{\geq1}_a
\]
over $\ArrayR{n}_a$ (\lk{section*.54}{Proposition\nobreakspace 1.1.24\null \nobreakspace\textup{{\textup  {(i)}}\null }}, \lk{section*.1723}{Theorem\nobreakspace 14.5.11\null \nobreakspace\textup{{\textup  {(ii)}}\null }}, \lk{section*.1728}{Proposition\nobreakspace 14.5.14\null \nobreakspace\textup{{\textup  {(i)}}\null }}).
The map $\ArrayR{n}^{\geq1}_a\to\ArrayR{n}_a$ is levelwise an equivalence onto a union of path components, and it is an equivalence at every $m$ with some $m_i=0$ (\lk{section*.1707}{Proposition\nobreakspace 14.4.22\null \nobreakspace\textup{{\textup  {(i)}}\null }}).
With~\lk{section*.2165}{\textup{{\textup  {(i)}}\null }}, this gives \lk{hypothesis.14.6.9}{Hypothesis\nobreakspace 14.6.9\null }.
Since $i_\varnothing$ is an equivalence at $1^{i-1}0^{n-i+1}$ and commutes with degeneracies, the last claim follows from \lk{section*.1729}{Proposition\nobreakspace 14.5.14\null \nobreakspace\textup{{\textup  {(ii)}}\null }}.

\emph{Assertion~\lk{section*.2167}{\textup{{\textup  {(iii)}}\null }}.}
The space $\cA_a$ corresponds to the union of path components $\psi_n\abs{\Mov^{\mathrm{cone}}_{n,a}}\subseteq\ArrayR{n}_a(1^n)$ (\lk{section*.1795}{Proposition\nobreakspace 14.7.21\null \nobreakspace\textup{{\textup  {(ii)}}\null }}).
It is disjoint from $\ArrayR{n}^{\geq1}_a(1^n)$ because an intrinsic normal cone has an interior vertex (\lk{definition.14.7.12}{Definition\nobreakspace 14.7.12\null }).
By \lk{lemma.17.2.17}{Lemma\nobreakspace 17.2.17\null } and \lk{lemma.17.2.13}{Lemma\nobreakspace 17.2.13\null }, $\gamma_{\mathrm{cl}}$ is an equivalence onto the union of path components represented by $\sNest^{\mathrm{atom},I}_{a,k+1}$.
Its arrays have one cluster, whereas those of $X^{\geq1}$ and $\cK_0$ have none, so \lk{lemma.17.2.8}{Lemma\nobreakspace 17.2.8\null } gives the disjointness.

\emph{Assertion~\lk{section*.2168}{\textup{{\textup  {(iv)}}\null }}.}
Boundary restriction takes values in the lower part (\lk{section*.1713}{Lemma\nobreakspace 14.5.3\null \nobreakspace\textup{{\textup  {(ii)}}\null }}), on which forgetting clusters is inverse to $i_\varnothing$.
So both attaching maps can be computed after forgetting clusters.
For $\cA_a$ this gives $\partial$, and for $\gamma_{\mathrm{cl}}$ it gives $\partial_{\mathrm{cl}}$ by \lk{lemma.17.2.37}{Lemma\nobreakspace 17.2.37\null }.
\end{proof}

\begin{lemma}[Cluster-admissible partitions form an admissible predicate]
\label{lem:emod-cluster-admissible-predicate}
Let $n\geq1$ and $a,k\geq0$, and let $M=\ArrCl{n}{a}{k,\mathrm{adm}}$ carry the map $M\to\Mov^{\geq0}_{n,a}$ that forgets clusters.
For $m\in(\Delta_{\inj}^{\op})^n$ with every $m_i\geq1$, put $M_{\mathrm{fix}}(m)=\ArrCl{n}{a}{k,\mathrm{adm}}[m]^{\mathrm{fix}}$ (\lk{notation.17.2.30}{Notation\nobreakspace 17.2.30\null }).
For $x\in M_{\mathrm{fix}}(m)_p$ and $q\in\Delta^p$, let $\Cut^{\mathrm{cl}}(x,q)$ be the poset of partitions of $R_m$ that are cluster-admissible on $x$ at $q$ (\lk{section*.2142}{Definition\nobreakspace 17.2.22\null \nobreakspace\textup{{\textup  {(1)}}\null }}).
Then $M$, the complexes $M_{\mathrm{fix}}(m)$, and the predicate $\Cut^{\mathrm{cl}}$ satisfy conditions~\lk{section*.1898}{\textup{{\textup  {(1)}}\null }} and~\lk{section*.1899}{\textup{{\textup  {(2)}}\null }} of \lk{proposition.14.9.10}{Proposition\nobreakspace 14.9.10\null }.
\end{lemma}
\begin{proof}[prf:emod-cluster-admissible-predicate]
Fix $m$ with every $m_i\geq1$.
For $x\in M_{\mathrm{fix}}(m)_p$, let $E$ be the normal family on $R_m$ obtained by gluing the cell families of $x$ and forgetting their internal grid faces (\lk{section*.1653}{Lemma\nobreakspace 14.3.6\null \nobreakspace\textup{{\textup  {(iii)}}\null }}), let $\mathcal K$ be its cluster set, and put $F_q=(e_0^*E)_q$.

\emph{Step~1: chart transport and affine pullbacks.}
The trivial Kan fibrations $M_{\mathrm{fix}}(m)\leftarrow M_{\mathrm{fix}}(m)\times\prod_{i=1}^n\Chart_{m_i}\to M(m)$ over the corresponding maps of moving arrays are those of \lk{section*.2159}{Lemma\nobreakspace 17.2.31\null \nobreakspace\textup{{\textup  {(iii)}}\null }}.
A root chart at $q$ carries the cluster-admissible partitions of $\phi^*x$ onto those of $x$ (\lk{section*.2158}{Lemma\nobreakspace 17.2.31\null \nobreakspace\textup{{\textup  {(ii)}}\null }}).
Pulling cell families, endpoint functions, and box charts back along affine maps defines affine pullbacks on $M_{\mathrm{fix}}(m)$ (\lk{definition.14.8.31}{Definition\nobreakspace 14.8.31\null }).
Distinct clusters stay distinct because their outer boxes are disjoint.
These pullbacks commute with forgetting clusters (\lk{section*.1553}{Theorem\nobreakspace 13.9.1\null \nobreakspace\textup{{\textup  {(iv)}}\null }}).

\emph{Step~2: $\Cut^{\mathrm{cl}}(x,q)$ is nonempty and closed under joins.}
The separators of a slicing tree avoid the outer boxes if and only if every outer box lies in the interior of a leaf.
In that case, $\operatorname{AtRep}_q(x)$ agrees with $F_q$ near every separator (\lk{lemma.17.2.20}{Lemma\nobreakspace 17.2.20\null }), so transversality for $\operatorname{AtRep}_q(x)$ is transversality for $F_q$.
Each outer box also contributes an interior vertex of $\operatorname{AtRep}_q(x)$ to its leaf (\lk{lemma.15.2.32}{Lemma\nobreakspace 15.2.32\null }), so a vertex-free leaf contains no outer box and a conical leaf contains at most one.
Hence $\Cut^{\mathrm{cl}}(x,q)$ consists of the partitions in $\Cut^{\mathrm{tr}}(\operatorname{AtRep}_q(x))$ (\lk{definition.14.8.1}{Definition\nobreakspace 14.8.1\null }) that refine $\cG_m$ and have every outer box in the interior of a leaf.
It is nonempty because $x$ is admissible.
It is closed under joins by \lk{section*.1801}{Lemma\nobreakspace 14.8.5\null \nobreakspace\textup{{\textup  {(iii)}}\null }}, because the separators of $P\vee P'$ lie in separators of $P$ and $P'$ (\lk{section*.1734}{Lemma\nobreakspace 14.6.6\null \nobreakspace\textup{{\textup  {(ii)}}\null }}).

\emph{Step~3: validity domains are open and commute with affine pullbacks.}
Let $P$ be a slicing partition of $R_m$ refining $\cG_m$.
Lift each cluster over $\Delta^p$ to a chart $\phi^{(\mathbf B)}\in(\Chart_k^{\mathrm{box}})_p$ (\lk{lemma.17.1.26}{Lemma\nobreakspace 17.1.26\null }), and rescale it to $\bar\phi^{(\mathbf B)}(y,q)=\phi^{(\mathbf B)}((k+1)y,q)$ on $D^n\times\Delta^p$.
The outer boxes have uniform collars (\lk{section*.2088}{Lemma\nobreakspace 17.1.29\null \nobreakspace\textup{{\textup  {(i)}}\null }}), so $S=\operatorname{AtRep}_{\delta'}(e_0^*E;\bar\phi)\in\Norm_{n,0}(\Delta^p)$ is defined for small $\delta'$ (\lk{construction.17.2.1}{Construction\nobreakspace 17.2.1\null }, \lk{lemma.17.2.2}{Lemma\nobreakspace 17.2.2\null }).
At each $q$, the families $S|_q$ and $\operatorname{AtRep}_q(x)$ agree outside the outer boxes.
On each outer box, both restrict to intrinsic normal cones with the same boundary (\lk{lemma.15.2.32}{Lemma\nobreakspace 15.2.32\null }, \lk{section*.1556}{Proposition\nobreakspace 13.10.1\null \nobreakspace\textup{{\textup  {(i)}}\null }}), so \lk{lemma.17.2.25}{Lemma\nobreakspace 17.2.25\null } gives a face-preserving isomorphism between them that fixes the boundary.
The outer boxes are collared in both families (\lk{lemma.17.2.2}{Lemma\nobreakspace 17.2.2\null }), so these isomorphisms glue to $S|_q\cong\operatorname{AtRep}_q(x)$ (\lk{lemma.17.2.24}{Lemma\nobreakspace 17.2.24\null }).
If every outer box lies in the interior of a leaf of $P$, this isomorphism is the identity near the separators and preserves every leaf.
By \lk{lemma.14.7.18}{Lemma\nobreakspace 14.7.18\null }, the validity domain of $P$ is
\[
  \{q\in\Delta^p:P\in\Cut^{\mathrm{cl}}(x,q)\}
  =\bigl\{q:\text{every }B_k(q)\text{ lies in the interior of a leaf of }P\bigr\}\cap\operatorname{Val}_P^{\mathrm{c}}(S).
\]
The first set is open by continuity of the endpoints, and the second by \lk{section*.1805}{Proposition\nobreakspace 14.8.6\null \nobreakspace\textup{{\textup  {(ii)}}\null }}.
The left side commutes with affine pullbacks because $\Cut^{\mathrm{cl}}$ is defined at each point.

\emph{Step~4: finite tests lift to $M_{\mathrm{fix}}(m)$.}
Consider a finite test on $(\Gamma,\Gamma_0)$ with chains $a_\tau$ and compact sets $K_{a_\tau}$ as in \lk{section*.1871}{Hypothesis\nobreakspace 14.8.32\null \nobreakspace\textup{{\textup  {(1)}}\null }}.
Present its partitions by trees with the root grid as a common prefix, whose separators are strong by \lk{section*.1653}{Lemma\nobreakspace 14.3.6\null \nobreakspace\textup{{\textup  {(iii)}}\null }}.
Every separator $S_v$ of such a tree is transverse over $K_{a(v)}$.
Indeed, each point of an $i$-separator lies on a leaf facet at the same level, hence on an $i$-separator of a transverse presentation, which misses the $(n-i)$-skeleton (\lk{section*.1768}{Lemma\nobreakspace 14.7.9\null \nobreakspace\textup{{\textup  {(iii)}}\null }}).
For small $\eta>0$, put
\[
  Z_{\mathrm{forb}}
  =\bigcup_{\sigma\in\Gamma}\,\bigcup_{\mathbf B\in\mathcal K_\sigma}\bigl\{(y,q)\in R_m\times\sigma:y\in B_k(q)^{+\eta}\bigr\}.
\]
By compactness, we can choose $\eta$ such that $Z_{\mathrm{forb}}$ is disjoint from $\bigcup_v(S_v\times K_{a(v)})$, the enlarged boxes over each point are disjoint and lie inside their top cells, and $\eta$ is a collar width for all outer boxes.

Keep the cluster lists constant along both homotopies.
Directed preparation (\lk{lemma.14.8.29}{Lemma\nobreakspace 14.8.29\null }) fixes the spatial coordinates and $e_0$.
It carries collar segments to collar segments and does not change the replaced families.
Slab compression (\lk{proposition.14.8.30}{Proposition\nobreakspace 14.8.30\null }) with avoidance locus $Z_{\mathrm{forb}}$ is stationary near the enlarged boxes, so it preserves their collars.
Both homotopies keep the root separators strong, so their restrictions to the root cells are normal (\lk{lemma.14.8.17}{Lemma\nobreakspace 14.8.17\null }) and form cluster arrays with the given lists (\lk{section*.2088}{Lemma\nobreakspace 17.1.29\null \nobreakspace\textup{{\textup  {(i)}}\null }}).
At $e_0$, the compression isotopy preserves the leaves of the chains $a_\tau$ over $K_{a_\tau}$ and is the identity on the enlarged boxes.
It therefore extends over the replacement atoms by the identity and preserves their leaf types (\lk{lemma.14.7.18}{Lemma\nobreakspace 14.7.18\null }).
Thus every partition of $a_\tau$ stays in $\Cut^{\mathrm{cl}}$ over $\tau$, and the lifts lie in $M_{\mathrm{fix}}(m)$.
They are compatible with faces and affine pullbacks because both homotopies and the lists are.
Together with Steps~1 to~3, this proves~\lk{section*.1898}{\textup{{\textup  {(1)}}\null }}.

\emph{Step~5: freezing and separated joins preserve $\Cut^{\mathrm{cl}}$.}
Let $P_{\mathrm{mov}}$ be a moving strong partition of $x$ with separated levels that lies pointwise in $\Cut^{\mathrm{cl}}$, and let $q_*\in\Delta^p$.
The graphs of its separators and of the closed outer boxes are disjoint compact sets, so they have an avoidance locus $Z_{\mathrm{forb}}$ as in Step~4.
By \lk{section*.1887}{Lemma\nobreakspace 14.9.3\null \nobreakspace\textup{{\textup  {(ii)}}\null }}, the isotopy from $P_{\mathrm{mov}}$ to constant levels close to those at $q_*$ is the identity near $Z_{\mathrm{forb}}$ and preserves $E$.
It extends over the replacement atoms by the identity and preserves leaf types and box counts, so the fixed partition lies in $\Cut^{\mathrm{cl}}$ near $q_*$.
The fibres of a separated join are the joins of the fibres (\lk{lemma.14.6.14}{Lemma\nobreakspace 14.6.14\null }), which lie in $\Cut^{\mathrm{cl}}$ by Step~2.
This proves~\lk{section*.1899}{\textup{{\textup  {(2)}}\null }}.
\end{proof}

\begin{lemma}[Evaluation of cluster-admissible chains]
\label{lem:emod-cluster-evaluations}
Let $n\geq1$ and $a,k\geq0$, put $M=\ArrCl{n}{a}{k,\mathrm{adm}}$, and let $\varepsilon\colon\cR^{\mathrm{cl}}_{a,k}\to M$ be the moving-root slicing diagram of \lk{construction.14.9.8}{Construction\nobreakspace 14.9.8\null } for the predicate $\Cut^{\mathrm{cl}}$ of \lk{lemma.17.2.39}{Lemma\nobreakspace 17.2.39\null }.
Then $\varepsilon$ satisfies condition~\lk{section*.1900}{\textup{{\textup  {(3)}}\null }} of \lk{proposition.14.9.10}{Proposition\nobreakspace 14.9.10\null }.
For a positive-root cell $\tau=(x,P_0\preceq\cdots\preceq P_b)$ with glued family $E$ and a strictly increasing multisimplex $t\in U_\tau^\natural(\ell)$, the evaluation $g_\tau^\natural(-,t)\in M(\ell)$ consists of the grid of $t$, the face-refined restrictions $E\|_I$ to its cells $I$, and, if every $\ell_i\geq1$, the clusters of $x$ whose outer boxes lie in a top cell of $t$.
\end{lemma}
\begin{proof}[prf:emod-cluster-evaluations]
\emph{Step~1: root blocks.}
Let $\alpha\colon m\to\ell$ be a grid operator with every $\ell_i\geq1$, let $Q$ be its root block, and clip the presenting trees of a chain in $\cR^{\mathrm{cl}}_{a,k}(m)$ to $Q$ (\lk{construction.14.6.3}{Construction\nobreakspace 14.6.3\null }).
Since the partitions refine the root grid, the leaves of the clipped trees are the leaves contained in $Q$.
Each clipped separator is strong, with a smaller width and the intersection of its enlargement with $Q$.
Hence the atlas regions on $Q$ are normal (\lk{section*.1884}{Lemma\nobreakspace 14.9.2\null \nobreakspace\textup{{\textup  {(ii)}}\null }}).
The clipped partitions are cluster-admissible on $\alpha^*x$ (\lk{section*.2155}{Lemma\nobreakspace 17.2.29\null \nobreakspace\textup{{\textup  {(iii)}}\null }}).
If some $\ell_i=0$, the operator forgets the chain.
These rules depend only on the order of the endpoints, so they commute with external and refinement operators and with chart transport.
By \lk{lemma.14.4.5}{Lemma\nobreakspace 14.4.5\null } and \lk{lemma.17.2.5}{Lemma\nobreakspace 17.2.5\null }, $\varepsilon$ is a slicing cell diagram (\lk{definition.14.6.18}{Definition\nobreakspace 14.6.18\null }).

\emph{Step~2: the evaluated families form a moving array.}
Choose $C\in\Rect(P_b)$ with $t\in G_{P_b}(C)$ (\lk{notation.14.6.5}{Notation\nobreakspace 14.6.5\null }).
Every full block between levels of this seed grid is a union of leaves (\lk{definition.14.6.4}{Definition\nobreakspace 14.6.4\null }), so every cell $I$ of $t$ is a face of a $P_b$-rectangle and belongs to the tuple-cell atlas of $P_b$ (\lk{construction.14.8.9}{Construction\nobreakspace 14.8.9\null }).
By \lk{section*.1884}{Lemma\nobreakspace 14.9.2\null \nobreakspace\textup{{\textup  {(ii)}}\null }}, the families $E\|_I$ are normal with the thresholds required in \lk{section*.1671}{Definition\nobreakspace 14.4.2\null \nobreakspace\textup{{\textup  {(2)}}\null }}.
They agree on common faces (\lk{section*.1381}{Lemma\nobreakspace 13.3.3\null \nobreakspace\textup{{\textup  {(i)}}\null }}) and form a moving array on the grid of $t$.
If $I^-$ and $I^+$ are adjacent cells of $t$, their common facet is covered by strong separators (\lk{section*.1828}{Lemma\nobreakspace 14.8.17\null \nobreakspace\textup{{\textup  {(i)}}\null }}), so gluing $E\|_{I^-}$ and $E\|_{I^+}$ along it gives $E\|_{I^-\cup I^+}$ (\lk{lemma.13.3.5}{Lemma\nobreakspace 13.3.5\null }).
Grid operators therefore act on these arrays by restriction of~$t$.

\emph{Step~3: the clusters and the admissible partition.}
Assume every $\ell_i\geq1$, and let $Q_t$ be the span of $t$.
At each $q$, every outer box lies in the interior of a leaf of $P_b(q)$, hence in the interior of a top cell of $t$ or outside $Q_t(q)$.
By continuity, the alternative and the top cell do not depend on $q\in\Delta^p$.
By compactness, the clusters in a top cell $I$ have uniform inner collars in $E\|_I$, so they satisfy \lk{definition.17.2.3}{Definition\nobreakspace 17.2.3\null } (\lk{section*.2088}{Lemma\nobreakspace 17.1.29\null \nobreakspace\textup{{\textup  {(i)}}\null }}).
Clip a presenting tree of $P_b$ to $Q_t$.
Its leaves are leaves of $P_b$ and refine the grid of $t$.
The replaced family of the evaluated array at $q$ is $\operatorname{AtRep}_q(x)\|_{Q_t(q)}$, because no separator cuts an outer box.
The clipped tree is transverse for this family by \lk{lemma.14.7.6}{Lemma\nobreakspace 14.7.6\null }.
Its leaves are thus vertex-free or intrinsic normal cones as before, and $g_\tau^\natural(-,t)\in M(\ell)_p$.

\emph{Step~4: naturality.}
The array $g_\tau^\natural(-,t)$ depends only on $x$ and $t$, and $g_\tau^\natural(-,\rho_\tau)=x=\varepsilon(\tau)$.
Grid operators restrict the families by Step~2 and keep the clusters inside the new span, as in \lk{section*.2122}{Construction\nobreakspace 17.2.4\null \nobreakspace\textup{{\textup  {(2)}}\null }}.
External pullback commutes with restriction, and it preserves the top cell containing each cluster.
A morphism of cells replaces $U_\tau^\natural$ by a subshape with the same levels (\lk{lemma.14.6.19}{Lemma\nobreakspace 14.6.19\null }), so it does not change the evaluation.
On a zero-root cell, the root shape is representable, and the grid operators of $M$ define the evaluation.
Hence the maps $g_\tau^\natural\colon\Delta^p\times U_\tau^\natural\to M$ are strict and natural in $\tau$.
\end{proof}

\begin{theorem}[Free generation of cluster arrays]
\label{thm:emod-cluster-generation}
Let $n\geq1$ and $a,k\geq0$, put $\cA_a=(\PastR{n}_a)_{\mathrm{atom}}$, let $\partial\colon\cA_a\to\Map(\partial c_n,\ArrayR{n-1}_a)$ be the atomic boundary map of \lk{theorem.14.9.14}{Theorem\nobreakspace 14.9.14\null }, and let $\partial_{\mathrm{cl}}\colon\NestR{n}[a,k]\to\partial\PastR{n}_a\simeq\Map(\partial c_n,\ArrayR{n-1}_a)$ be the boundary restriction of \lk{notation.17.1.31}{Notation\nobreakspace 17.1.31\null }.
Then $\Array^{\mathrm{cl}}(\FlagR{n})[a,k]$ (\lk{construction.17.2.35}{Construction\nobreakspace 17.2.35\null }) lies in the essential image of $N_n\colon\Free_n\hookrightarrow\Seg_n$.
The inclusion $i_\varnothing$ of arrays without clusters (\lk{section*.2165}{Lemma\nobreakspace 17.2.38\null \nobreakspace\textup{{\textup  {(i)}}\null }}), restricted to $\ArrayR{n-1}_a$ and to $\cA_a$, and the cluster generator map $\gamma_{\mathrm{cl}}$ on $\NestR{n}[a,k]$ (\lk{construction.17.2.36}{Construction\nobreakspace 17.2.36\null }) induce an equivalence in $\Free_n$,
\[
  \ArrayR{n}_a[\partial_{\mathrm{cl}}]
  \simeq\ArrayR{n-1}_a[\partial\amalg\partial_{\mathrm{cl}}]
  \xrightarrow{\;\simeq\;}
  \Array^{\mathrm{cl}}(\FlagR{n})[a,k],
\]
where $\ArrayR{n}_a[\partial_{\mathrm{cl}}]$ is the attachment along $\partial_{\mathrm{cl}}$ followed by $\ArrayR{n-1}_a\to\ArrayR{n}_a$.
In particular, $\Gen_n(\Array^{\mathrm{cl}}(\FlagR{n})[a,k])\simeq\cA_a\amalg\NestR{n}[a,k]$.
\end{theorem}
\begin{proof}[prf:emod-cluster-generation]
Put $X=\Array^{\mathrm{cl}}(\FlagR{n})[a,k]\in\Seg_n$ and $M=\ArrCl{n}{a}{k,\mathrm{adm}}$, and let $X^{\geq1}\subseteq X$ and $\cK_0,\cK_1\subseteq X(1^n)$ be as in \lk{lemma.17.2.38}{Lemma\nobreakspace 17.2.38\null }.

\emph{Step~1: the cluster-admissible chains resolve $M$ and have compatible shape evaluations.}
The functor $M$ is Kan-valued by \lk{lemma.17.2.32}{Lemma\nobreakspace 17.2.32\null }, and \lk{lemma.17.2.33}{Lemma\nobreakspace 17.2.33\null } gives an equivalence $\psi\colon\abs{M}\xrightarrow{\simeq}X|_{(\Delta_{\inj}^{\op})^n}$, as in \lk{hypothesis.14.6.16}{Hypothesis\nobreakspace 14.6.16\null }.
By \lk{lemma.17.2.39}{Lemma\nobreakspace 17.2.39\null } and \lk{lemma.17.2.40}{Lemma\nobreakspace 17.2.40\null }, \lk{proposition.14.9.10}{Proposition\nobreakspace 14.9.10\null } applies to the diagram $\varepsilon\colon\cR^{\mathrm{cl}}_{a,k}\to M$ of moving strong cluster-admissible chains.
So $\varepsilon$ satisfies \lk{definition.14.6.22}{Definition\nobreakspace 14.6.22\null }\lk{section*.1758}{\textup{{\textup  {(1)}}\null }}--\lk{section*.1759}{\textup{{\textup  {(2)}}\null }}, with shape evaluations $g_\tau$ that extend the strict evaluations $\psi\abs{g_\tau^\natural}$.

\emph{Step~2: leaf types, as in~\lk{section*.1760}{\textup{{\textup  {(3)}}\null }} of \lk{definition.14.6.22}{Definition\nobreakspace 14.6.22\null }.}
Let $\tau=(x,P_0\preceq\cdots\preceq P_b)$ be a positive-root cell over $\Delta^p$ with glued family $E$.
Call a leaf $C\in P_b$ \emph{lower} if it contains no outer box and is vertex-free on $e_0^*E$, \emph{$0$-atomic} if it contains no outer box and is an intrinsic normal cone of $e_0^*E$, and \emph{$1$-atomic} if it contains an outer box.
By \lk{section*.2142}{Definition\nobreakspace 17.2.22\null \nobreakspace\textup{{\textup  {(1)}}\null }}, every leaf has one of these types, and a $1$-atomic leaf contains exactly one outer box.
The type of a leaf does not depend on $q\in\Delta^p$: each outer box stays inside its leaf, and the types of leaves without outer boxes are locally constant (\lk{section*.1804}{Proposition\nobreakspace 14.8.6\null \nobreakspace\textup{{\textup  {(i)}}\null }}).

On the corner grid of a leaf $C$, the evaluation is $E\|_C$ together with the clusters in $C$ (\lk{lemma.17.2.40}{Lemma\nobreakspace 17.2.40\null }).
For a $0$-atomic leaf, it lies in $\Mov^{\mathrm{cone}}_{n,a}$, so $g_\tau(-,\Box_C)$ takes values in $\cK_0$.
Let $C$ be $1$-atomic with cluster $\mathbf B$.
The restriction $\operatorname{AtRep}_q(x)\|_C$ has an interior vertex, so by admissibility it is an intrinsic normal cone.
By \lk{section*.2154}{Lemma\nobreakspace 17.2.29\null \nobreakspace\textup{{\textup  {(ii)}}\null }}, this is the condition of \lk{definition.17.2.11}{Definition\nobreakspace 17.2.11\null } in a box chart of the chain, so
\[
  \bigl((B_0\boxin\cdots\boxin B_k\boxin C),\,E\|_C\bigr)\in\sNest^{\mathrm{atom},I}_{a,k+1},
\]
and $g_\tau(-,\Box_C)$ takes values in $\cK_1$.

Next let $C\in V_\tau$.
Every full block of its seed grid is a union of lower leaves.
It contains no outer box, and its initial family has no interior vertex, since the separators avoid the $0$-skeleton (\lk{section*.1768}{Lemma\nobreakspace 14.7.9\null \nobreakspace\textup{{\textup  {(iii)}}\null }}).
By \lk{section*.1567}{Lemma\nobreakspace 13.10.6\null \nobreakspace\textup{{\textup  {(ii)}}\null }} and the Segal condition, the evaluation on $G_{P_b}(C)$ takes values in $X^{\geq1}$.
A multisimplex of the boundary seed union is constant in some direction, so its evaluation factors through a zero slice, where $X^{\geq1}=X$.
Therefore $g_\tau|_{\abs{\Delta^p}\times S_\tau}$ factors through $X^{\geq1}$.

Over $M^{\geq1}$, there are no clusters and the initial families have no interior vertices, so every leaf is lower.
The preimages of $\cK_0$ and $\cK_1$ in $M(1^n)$ are $\Mov^{\mathrm{cone}}_{n,a}$ and $\sNest^{\mathrm{atom},I}_{a,k+1}$ (\lk{lemma.17.2.33}{Lemma\nobreakspace 17.2.33\null }).
On both, the uncut partition is cluster-admissible at every $q\in\Delta^p$.
For $\Mov^{\mathrm{cone}}_{n,a}$ this holds because the cone type is constant on $\Delta^p$ (\lk{section*.1804}{Proposition\nobreakspace 14.8.6\null \nobreakspace\textup{{\textup  {(i)}}\null }}), and for $\sNest^{\mathrm{atom},I}_{a,k+1}$ by definition.
The constant uncut chains thus define the required simplicial sections.

\emph{Step~3: deletion of the terminal partition, as in~\lk{section*.1761}{\textup{{\textup  {(4)}}\null }} of \lk{definition.14.6.22}{Definition\nobreakspace 14.6.22\null }.}
Let $b\geq1$, let $C\in P_{b-1}$, and clip a presenting tree of $P_b$ with separated levels to $C$.
At every $q$, the clipped tree is transverse for $\operatorname{AtRep}_q(x)\|_C$ (\lk{lemma.14.7.6}{Lemma\nobreakspace 14.7.6\null }).
If $C$ is lower, then every leaf of $P_b$ in $C$ is lower by \lk{lemma.14.8.2}{Lemma\nobreakspace 14.8.2\null }.

Let $C$ be $r$-atomic.
Then $\operatorname{AtRep}_q(x)\|_C$ is an intrinsic normal cone with a unique spatial-interior $0$-stratum $\{o_C\}$, which is a vertex of $e_0^*E$ if $r=0$ and the replacement vertex inside the outer box if $r=1$.
Apply \lk{lemma.14.8.3}{Lemma\nobreakspace 14.8.3\null } at each cut of the clipped tree whose node contains $o_C$.
The cut misses $o_C$, the child containing $o_C$ is again a cone, and the interior strata of the other child have dimension at least $n-i+1$ if the cut has coordinate $i$.
This gives a clipped slicing branch $C=N_0\supset\cdots\supset N_s$ with $o_C\in N_s$, cut in coordinates $i_1,\ldots,i_s$.
Since the separators avoid the outer box of $C$ when $r=1$, this box lies in $N_s$.
So $N_s\in P_b$ is $r$-atomic, and the complements $N'_{j+1}=\overline{N_j\setminus N_{j+1}}$ contain no outer box and no interior vertex.
In particular, all their leaves are lower, and $N'_{j+1}\in V_\tau$.
Since leaf types do not depend on $q$, neither does the branch.

On $N'_{j+1}$, the replaced family is the original initial family.
Its interior strata have dimension at least $n-i_{j+1}+1$, so $E\|_{N'_{j+1}}$ has threshold $n-i_{j+1}+1$ by \lk{section*.1567}{Lemma\nobreakspace 13.10.6\null \nobreakspace\textup{{\textup  {(ii)}}\null }}.
Hence $g_\tau(-,\Box_{N'_{j+1}})\in X^{\geq n-i_{j+1}+1}(1^n)$ by \lk{section*.2166}{Lemma\nobreakspace 17.2.38\null \nobreakspace\textup{{\textup  {(ii)}}\null }}.
Finally, a morphism between positive-root cells that fixes the terminal partition keeps whole leaves and pulls back their families and clusters, so it preserves leaf types.

\emph{Step~4: conclusion.}
By Steps~1 to~3, $\varepsilon$ is a moving-slicing resolution of $(X,X^{\geq1},(\cK_0,\cK_1))$.
The equivalences $\cA_a\xrightarrow{\simeq}\cK_0$ and $\NestR{n}[a,k]\xrightarrow{\simeq}\cK_1$ of \lk{section*.2167}{Lemma\nobreakspace 17.2.38\null \nobreakspace\textup{{\textup  {(iii)}}\null }} have the attaching maps $\partial$ and $\partial_{\mathrm{cl}}$ by \lk{section*.2168}{Lemma\nobreakspace 17.2.38\null \nobreakspace\textup{{\textup  {(iv)}}\null }}.
So \lk{proposition.14.6.23}{Proposition\nobreakspace 14.6.23\null } gives the equivalence
\[
  N_n\bigl(\ArrayR{n-1}_a[\partial\amalg\partial_{\mathrm{cl}}]\bigr)
  \xrightarrow{\;\simeq\;}
  \Array^{\mathrm{cl}}(\FlagR{n})[a,k].
\]
By \lk{theorem.14.9.14}{Theorem\nobreakspace 14.9.14\null }, $\ArrayR{n-1}_a[\partial]\simeq\ArrayR{n}_a$ under $\ArrayR{n-1}_a$.
Pasting the pushouts of \lk{definition.2.1.1}{Definition\nobreakspace 2.1.1\null } therefore gives $\ArrayR{n-1}_a[\partial\amalg\partial_{\mathrm{cl}}]\simeq\ArrayR{n}_a[\partial_{\mathrm{cl}}]$.
By \lk{lemma.2.8.2}{Lemma\nobreakspace 2.8.2\null }, this category is free, with top generators $\Gen_n(\ArrayR{n}_a)\amalg\NestR{n}[a,k]\simeq\cA_a\amalg\NestR{n}[a,k]$.
Since $N_n$ is fully faithful (\lk{theorem.A.3.6}{Theorem\nobreakspace A.3.6\null }), the displayed equivalence lies in $\Free_n$.
\end{proof}

\begin{corollary}[Cluster arrays form a functor into $\Free_n$]
\label{cor:emod-cluster-arrays-free-functor}
For $n\geq1$, $\Array^{\mathrm{cl}}(\FlagR{n})[\bullet,\bullet]$ (\lk{construction.17.2.35}{Construction\nobreakspace 17.2.35\null }) lifts uniquely to a functor $\Delta^{\op}\times\Delta_{+,\inj}^{\op}\to\Free_n$.
\end{corollary}
\begin{proof}[prf:emod-cluster-arrays-free-functor]
By \lk{theorem.17.2.41}{Theorem\nobreakspace 17.2.41\null } (and \lk{theorem.14.9.14}{Theorem\nobreakspace 14.9.14\null } at $k=-1$), every $\Array^{\mathrm{cl}}(\FlagR{n})[a,k]$ lies in the essential image of $N_n\colon\Free_n\hookrightarrow\Seg_n$, which is fully faithful (\lk{theorem.A.3.6}{Theorem\nobreakspace A.3.6\null }).
\end{proof}

\begin{lemma}[Initial-vertex-preserving and outer-box-preserving operators are inert]
\label{lem:emod-cluster-operators-inert}
Let $n\geq1$, and use \lk{corollary.17.2.42}{Corollary\nobreakspace 17.2.42\null }.
Every directed operator $\alpha^*\colon\Array^{\mathrm{cl}}(\FlagR{n})[a,k]\to\Array^{\mathrm{cl}}(\FlagR{n})[a',k]$ with $\alpha(0)=0$ in $\Delta$, and every nesting operator $\theta^*\colon\Array^{\mathrm{cl}}(\FlagR{n})[a,k]\to\Array^{\mathrm{cl}}(\FlagR{n})[a,k']$ with $\theta(k')=k$ in $\Delta_{\inj}$, is inert in $\Free_n$ (\lk{definition.1.2.11}{Definition\nobreakspace 1.2.11\null }).
\end{lemma}
\begin{proof}[prf:emod-cluster-operators-inert]
For $k=-1$, the claim about directed operators is \lk{proposition.14.9.16}{Proposition\nobreakspace 14.9.16\null }, because $\Array^{\mathrm{cl}}(\FlagR{n})[a,-1]=\ArrayR{n}_a$.
Assume $k\geq0$.
Every $\alpha\colon[a']\to[a]$ with $\alpha(0)=0$ preserves $e_0^*$, sending $\cA_a\to\cA_{a'}$ and $\sNest^{\mathrm{atom},I}_{a,k+1}\to\sNest^{\mathrm{atom},I}_{a',k+1}$ over the inert functor $\alpha^*\colon\ArrayR{n-1}_a\inertto\ArrayR{n-1}_{a'}$ (\lk{proposition.14.9.16}{Proposition\nobreakspace 14.9.16\null }).
By \lk{theorem.17.2.41}{Theorem\nobreakspace 17.2.41\null } and \lk{theorem.2.3.25}{Theorem\nobreakspace 2.3.25\null }, $\alpha^*\colon\Array^{\mathrm{cl}}(\FlagR{n})[a,k]\inertto\Array^{\mathrm{cl}}(\FlagR{n})[a',k]$ is inert.
Every $\theta\colon[k']\to[k]$ in $\Delta_{\inj}$ with $\theta(k')=k$ preserves the outermost box $B_k$ of every cluster, hence preserves $\operatorname{AtRep}_q(x)$ and maps $\sNest^{\mathrm{atom},I}_{a,k+1}\to\sNest^{\mathrm{atom},I}_{a,k'+1}$ while fixing $\ArrayR{n-1}_a$ and $\cA_a$.
By \lk{theorem.17.2.41}{Theorem\nobreakspace 17.2.41\null } and \lk{theorem.2.3.25}{Theorem\nobreakspace 2.3.25\null }, $\theta^*\colon\Array^{\mathrm{cl}}(\FlagR{n})[a,k]\inertto\Array^{\mathrm{cl}}(\FlagR{n})[a,k']$ is inert.
\end{proof}

\begin{proposition}[Cluster extraction is natural]
\label{prop:emod-cluster-extraction}
Let $n\geq1$, and use \lk{construction.17.2.7}{Construction\nobreakspace 17.2.7\null } and \lk{corollary.17.2.42}{Corollary\nobreakspace 17.2.42\null }.
The cluster-extraction maps $\operatorname{extr}_k$ are strict natural maps of $(\Delta_{\inj}^{\op})^n$-diagrams, strictly natural in $[a]\in\Delta^{\op}$ and $[k]\in\Delta_{\inj}^{\op}$.
They induce a natural transformation in $\Fun(\Delta^{\op}\times\Delta_{\inj}^{\op},\Catn{n})$,
\[
  \operatorname{extr}\colon\Array^{\mathrm{cl}}(\FlagR{n})[\bullet,\bullet]\longrightarrow\Bdeloop{n}\operatorname{Tr}_1\bigl(\NestR{n}[\bullet,\bullet]\bigr),
\]
sending $\ArrayR{n}_a$ to $0$ and every $x\in\NestR{n}[a,k]$ to $x\in\operatorname{Tr}_1(\NestR{n}[a,k])$.
\end{proposition}
\begin{proof}[prf:emod-cluster-extraction]
External and directed operators pull back the cluster families, and every nesting operator $\theta\colon[k']\to[k]$ in $\Delta_{\inj}$ restricts each box chain to $B_{\theta(0)}\boxin\cdots\boxin B_{\theta(k')}$.
These operations preserve cluster counts and commute with restriction to the outermost box $B_{\theta(k')}$ (\lk{lemma.17.2.5}{Lemma\nobreakspace 17.2.5\null }, \lk{lemma.17.2.8}{Lemma\nobreakspace 17.2.8\null }).
Grid restrictions select the corresponding entries.
Deleting an interior separator retains every cluster (\lk{lemma.17.2.5}{Lemma\nobreakspace 17.2.5\null }), so it adds the cluster counts in the merged cells, matching the addition in $\operatorname{Tr}_1$ (\lk{notation.17.2.6}{Notation\nobreakspace 17.2.6\null }, \lk{construction.17.2.7}{Construction\nobreakspace 17.2.7\null }).
Thus $\operatorname{extr}_k$ commutes strictly with all external, directed, nesting, and grid operators.

In each spatial direction $1\leq i\leq n$, let $(Y^{(i)},\pi^{(i)},u_i,\sigma^{\mathrm l}_i,\sigma^{\mathrm r}_i)$ be the strict unit data on $\ArrCl{n}{a}{k}$ (\lk{proposition.17.2.34}{Proposition\nobreakspace 17.2.34\null }, \lk{proposition.14.4.18}{Proposition\nobreakspace 14.4.18\null }) and let $(Y'^{(i)},\pi'^{(i)},u'_i,\sigma^{\mathrm l\prime}_i,\sigma^{\mathrm r\prime}_i)$ be the strict unit data on the restriction
\[
  \operatorname{Bar}_n\bigl(\operatorname{Tr}_1(\sNest_{a,k})\bigr)\big|_{(\Delta_{\inj}^{\op})^n},
\]
with $Y'^{(i)}$ constant at $\Delta^0$ when $m_i=0$.
When $m_i=0$, every cluster array has $\mathcal K=\varnothing$ and maps under $\operatorname{extr}_k$ to the unique $0$-element of the bar nerve, so $\pi'^{(i)}\circ\operatorname{extr}_k=g^{(i)}\circ\pi^{(i)}$ for the unique map $g^{(i)}\colon Y^{(i)}\to Y'^{(i)}$.
Moreover, $u_i$ inserts a slab with $\mathcal K=\varnothing$ (\lk{proposition.17.2.34}{Proposition\nobreakspace 17.2.34\null }), which $\operatorname{extr}_k$ sends to $0$, matching the degeneracy $u'_i$ of the bar nerve; hence $\operatorname{extr}_k\circ u_i=u'_i\circ\operatorname{extr}_k$.
By \lk{section*.1684}{Lemma\nobreakspace 14.4.7\null \nobreakspace\textup{{\textup  {(ii)}}\null }} and \lk{lemma.14.4.9}{Lemma\nobreakspace 14.4.9\null }, $\abs{\operatorname{extr}_k}$ extends uniquely to a natural transformation
\[
  N_n\bigl(\Array^{\mathrm{cl}}(\FlagR{n})[\bullet,\bullet]\bigr)
  \longrightarrow
  \abs{\operatorname{Bar}_n\bigl(\operatorname{Tr}_1(\sNest_{\bullet,\bullet})\bigr)}
  \simeq N_n\bigl(\Bdeloop{n}\operatorname{Tr}_1(\NestR{n}[\bullet,\bullet])\bigr).
\]
Full faithfulness of $N_n$ (\lk{theorem.A.3.6}{Theorem\nobreakspace A.3.6\null }) lifts this uniquely to $\operatorname{extr}$ in $\Fun(\Delta^{\op}\times\Delta_{\inj}^{\op},\Catn{n})$.
It sends $\ArrayR{n}_a$ (zero clusters) to $0$.
Under $\Theta$ (\lk{lemma.17.2.9}{Lemma\nobreakspace 17.2.9\null }) and \lk{lemma.17.2.17}{Lemma\nobreakspace 17.2.17\null }, $\operatorname{extr}_k$ acts on $\sNest^{\mathrm{atom},I}_{a,k+1}$ as $d_{\mathrm{last}}$, and $d_{\mathrm{last}}\circ u_k=\id$ strictly (\lk{lemma.17.1.45}{Lemma\nobreakspace 17.1.45\null }), so $\operatorname{extr}$ sends every $x\in\NestR{n}[a,k]$ to itself.
\end{proof}

\section{Substitution diagrams and the Nested Box Theorem}\label{sec:emod-substitution-units}

Degree-one substitution diagrams into cluster arrays (\lk{definition.17.3.2}{Definition\nobreakspace 17.3.2\null }) assemble a span of equivalences comparing $\NestR{n}$ with $\Nest_n$ on $\Delta^{\op}\times\Delta_{\inj}^{\op}$ (\lk{proposition.17.3.18}{Proposition\nobreakspace 17.3.18\null }).
Transporting quasi-unitality across this comparison establishes the Nested Box Theorem (\lk{theorem.17.3.20}{Theorem\nobreakspace 17.3.20\null }), identifies the box staircase with $\Mol_n^+$ (\lk{corollary.17.3.23}{Corollary\nobreakspace 17.3.23\null }), gives semi-simplicial and fixed-cube presentations of staircases (\lk{lemma.7.1.35}{Lemma\nobreakspace 7.1.35\null }, \lk{lemma.17.3.26}{Lemma\nobreakspace 17.3.26\null }), and identifies the nesting degeneracy of $\NestR{n}$ with outer collar inflation (\lk{proposition.17.3.27}{Proposition\nobreakspace 17.3.27\null }).

\begin{construction}[The indexing fibration and the cluster-array diagram]
\label{con:emod-substitution-indexing}
Let $n\geq1$.
Keep the triangle poset $T_b=\{(i,j):-1\leq i\leq j\leq b,\ j\geq0\}$ of \lk{definition.7.1.25}{Definition\nobreakspace 7.1.25\null }, and write $T_b^{\geq0}=\{(i,j)\in T_b:i\geq0\}$.
Let
\[
  p\colon\mathcal T\longrightarrow\Delta^{\op}\times\Delta_{\inj}^{\op}
\]
be the Cartesian fibration classifying $([a],[b])\mapsto[a]\times T_b$, whose objects are the tuples $([a],[b];s,i,j)$ with $0\leq s\leq a$ and $(i,j)\in T_b$.
Its morphisms $([a],[b];s,i,j)\to([a'],[b'];s',i',j')$ are the pairs $(\alpha\colon[a']\to[a],\theta\colon[b']\to[b])$ with $\alpha(s')\geq s$, $\theta(i')\leq i$, and $\theta(j')\geq j$, where we put $\theta(-1)=-1$.
Define a functor $\mathcal D\colon\mathcal T\to\Free_n$ sending $([a],[b];s,i,j)$ to $\Array^{\mathrm{cl}}(\FlagR{n})[a-s,i]$ (\lk{construction.17.2.35}{Construction\nobreakspace 17.2.35\null }, \lk{corollary.17.2.42}{Corollary\nobreakspace 17.2.42\null }) and sending a morphism $(\alpha,\theta)$ to $(\bar\alpha,\bar\theta)^*$, where $\bar\alpha\colon[a'-s']\to[a-s]$ is given by $\bar\alpha(r)=\alpha(s'+r)-s$ and $\bar\theta=\theta|_{[i']}\colon[i']\to[i]$ in $\Delta_{+,\inj}$.
Write $\mathcal D_{a,b}\colon[a]\times T_b\to\Free_n$ for the fibre restriction of $\mathcal D$ over $([a],[b])$; it acts along the suffix inclusions $[a-s']\to[a-s]$ and the prefix inclusions $\iota_{i',i}\colon[i']\to[i]$.
\end{construction}

\begin{definition}[Substitution diagrams]
\label{def:emod-substitution-diagrams}
Let $n\geq1$ and $([a],[b])\in\Delta^{\op}\times\Delta_{\inj}^{\op}$, and use \lk{construction.17.3.1}{Construction\nobreakspace 17.3.1\null }.
Let $\operatorname{Subst}_{a,b}$ be the space of pairs $(F,\varphi)$ consisting of a functor $F\colon[a]\times T_b\to\Catn{n}$ and a natural transformation $\varphi\colon F\to\mathcal D_{a,b}$ such that:
\begin{enumerate}[label=\textup{(\arabic*)}]
  \item\ilb{item:emod-substitution-diagrams-inert-structural-maps-atomic-diagonal-terms}
    for every $(s,i,j)\in[a]\times T_b$, the map $\varphi_{s,i,j}\colon F(s,i,j)\inertto\Array^{\mathrm{cl}}(\FlagR{n})[a-s,i]$ is inert, and for every $0\leq s\leq a$ and $0\leq j\leq b$, $F(s,j,j)$ is an $n$-atom whose unique generating $n$-cell maps under $\varphi_{s,j,j}$ into $\NestR{n}[a-s,j]\subseteq\Gen_n(\Array^{\mathrm{cl}}(\FlagR{n})[a-s,j])$;
  \item\ilb{item:emod-substitution-diagrams-active-transitions-molecular-terms}
    for every $0\leq s\leq s'\leq a$ and $(i,j)\leq(i',j)$ in $T_b$, the transition $F(s,i,j)\to F(s',i',j)$ is active, and every $F(s,i,j)$ is a molecule;
  \item\ilb{item:emod-substitution-diagrams-total-cluster-condition}
    for every $(s,i,j)\in[a]\times T_b^{\geq0}$, the composite $\operatorname{extr}\circ\varphi_{s,i,j}\colon F(s,i,j)\to\Bdeloop{n}\operatorname{Tr}_1(\NestR{n}[a-s,i])$ (\lk{proposition.17.2.44}{Proposition\nobreakspace 17.2.44\null }) assigns total cluster degree~$1$ to the mark of $F(s,i,j)$.
\end{enumerate}
In~\lk{section*.2178}{\textup{{\textup  {(3)}}\null }}, the \emph{mark} of $F(s,i,j)$ is the composite $c_n\to F(s,j,j)\to F(s,i,j)$ of the mark of the atom $F(s,j,j)$ (\lk{lemma.3.4.5}{Lemma\nobreakspace 3.4.5\null }) with the active transition of~\lk{section*.2177}{\textup{{\textup  {(2)}}\null }}.
A cell of $\Bdeloop{n}\operatorname{Tr}_1(\NestR{n}[a-s,i])$ has \emph{total cluster degree~$1$} if its image under $\operatorname{Tr}_1(\NestR{n}[a-s,i])\to\operatorname{Tr}_1(\ast)$ is $\ast$.
\end{definition}

\begin{notation}[Punctured and quotient substitution categories]
\label{not:emod-punctured-quotient}
For $n\geq1$, $(F,\varphi)\in\operatorname{Subst}_{a,b}$ (\lk{definition.17.3.2}{Definition\nobreakspace 17.3.2\null }), and $(s,i,j)\in[a]\times T_b^{\geq0}$, form the composite $F(s,i,j)\xrightarrow{\operatorname{extr}\circ\varphi_{s,i,j}}\Bdeloop{n}\operatorname{Tr}_1(\NestR{n}[a-s,i])\to\Bdeloop{n}\operatorname{Tr}_1(\ast)$ (\lk{proposition.17.2.44}{Proposition\nobreakspace 17.2.44\null }), and put
\[
  F^-(s,i,j)=F(s,i,j)\mathop{\times}_{\Bdeloop{n}\operatorname{Tr}_1(\ast)}\{\bullet\},
  \qquad
  \overline F(s,i,j)=F(s,i,j)\mathop{\amalg}_{F^-(s,i,j)}\{\bullet\}
\]
in $(\Catn{n})_{/\Bdeloop{n}\operatorname{Tr}_1(\ast)}$.
\end{notation}

\begin{notation}[The collapsed globe]
\label{not:emod-collapsed-globe}
For $n\geq1$, put $Q=c_n\amalg_{\partial c_n}\{\bullet\}$, regarded as an object of $(\Catn{n})_{/\Bdeloop{n}\operatorname{Tr}_1(\ast)}$ via the functor sending the generating $n$-cell of $c_n$ to $\ast\in\operatorname{Tr}_1(\ast)$ and $\{\bullet\}$ to $0$ (\lk{notation.17.2.6}{Notation\nobreakspace 17.2.6\null }).
\end{notation}

\begin{lemma}[The collapsed globe is rigid and corepresents $S$]
\label{lem:emod-collapsed-globe}
Let $n\geq1$, and let $Q$ be the collapsed globe of \lk{notation.17.3.4}{Notation\nobreakspace 17.3.4\null }.
Then
\[
  \operatorname{End}_{/\Bdeloop{n}\operatorname{Tr}_1(\ast)}(Q)\;\simeq\;\ast,
\]
and evaluation at the generating $n$-cell induces an equivalence, natural in $S\in\Spa$,
\[
  \Map_{/\Bdeloop{n}\operatorname{Tr}_1(\ast)}\bigl(Q,\,\Bdeloop{n}\operatorname{Tr}_1(S)\bigr)\;\simeq\;S.
\]
\end{lemma}
\begin{proof}[prf:emod-collapsed-globe]
Write $Q=\{\bullet\}[\partial_0]$, the free attachment of a single $n$-cell along $\partial_0\colon\partial c_n\to\{\bullet\}$.
By \lk{corollary.2.3.24}{Corollary\nobreakspace 2.3.24\null }, we have $Q_{\leq n-1}\simeq\{\bullet\}$.
Since all lower generator spaces $\Gen_\ell(\{\bullet\})$ ($1\leq\ell<n$) are empty, every excess $\delta_\ell^\pm$ ($1\leq\ell<n$) of \lk{lemma.2.4.21}{Lemma\nobreakspace 2.4.21\null } vanishes on $\Map(c_n,Q)\times_{\N}\{1\}$.
The structural map $Q\to\Bdeloop{n}\operatorname{Tr}_1(\ast)$ factors through the degree grading $Q\to\Bdeloop{n}\N$ (\lk{lemma.2.3.21}{Lemma\nobreakspace 2.3.21\null }, \lk{theorem.2.3.22}{Theorem\nobreakspace 2.3.22\null }).
Because $\N\to\operatorname{Tr}_1(\ast)$ has fibre $\{1\}$ over $\ast$ (\lk{notation.17.2.6}{Notation\nobreakspace 17.2.6\null }), \lk{section*.192}{Lemma\nobreakspace 2.4.21\null \nobreakspace\textup{{\textup  {(ii)}}\null }} gives
\[
  \Map_{/\Bdeloop{n}\operatorname{Tr}_1(\ast)}(c_n,Q)
  \;\simeq\;
  \Map(c_n,Q)\times_{\N}\{1\}
  \;\simeq\;\ast.
\]
Since $(\Bdeloop{n}\operatorname{Tr}_1(\ast))_{\leq n-1}\simeq\{\bullet\}\simeq Q_{\leq n-1}$, both $\Map_{/\Bdeloop{n}\operatorname{Tr}_1(\ast)}(\partial c_n,Q)$ and $\Map_{/\Bdeloop{n}\operatorname{Tr}_1(\ast)}(\{\bullet\},Q)$ are contractible, so the pushout $Q=c_n\amalg_{\partial c_n}\{\bullet\}$ yields $\operatorname{End}_{/\Bdeloop{n}\operatorname{Tr}_1(\ast)}(Q)\simeq\ast$.

Let $S\in\Spa$.
Since $(N_n\Bdeloop{n}\operatorname{Tr}_1(S))_{1^n}\simeq\operatorname{Tr}_1(S)$ and $(\Bdeloop{n}\operatorname{Tr}_1(S))_{\leq n-1}\simeq\{\bullet\}$ (and likewise for $S=\ast$), the pushout $Q=c_n\amalg_{\partial c_n}\{\bullet\}$ gives, naturally in $S\in\Spa$,
\[
  \Map_{/\Bdeloop{n}\operatorname{Tr}_1(\ast)}\bigl(Q,\,\Bdeloop{n}\operatorname{Tr}_1(S)\bigr)
  \;\simeq\;
  \Map_{/\Bdeloop{n}\operatorname{Tr}_1(\ast)}\bigl(c_n,\,\Bdeloop{n}\operatorname{Tr}_1(S)\bigr)
  \;\simeq\;
  \fib_\ast\bigl(\operatorname{Tr}_1(S)\to\operatorname{Tr}_1(\ast)\bigr)
  \;\simeq\;S.
\]
\end{proof}

\begin{lemma}[The cluster label of a mark]
\label{lem:emod-cluster-label-of-mark}
Let $n\geq1$ and $r,k\geq0$, let $(P,p)\in\Mol_n$, let $h\colon P\inertto\Array^{\mathrm{cl}}(\FlagR{n})[r,k]$ be inert, and put $S=\NestR{n}[r,k]$ and $g=\operatorname{extr}\circ h$ (\lk{proposition.17.2.44}{Proposition\nobreakspace 17.2.44\null }).
If $g_*(p)$ lies in the summand $S$ of $\operatorname{Tr}_1(S)$, then exactly one top generator of $P$ maps into $S$ under $h$.
Its image is $g_*(p)\in S$, and every other top generator of $P$ maps into $\ArrayR{n}_r$.
\end{lemma}
\begin{proof}[prf:emod-cluster-label-of-mark]
\emph{Step~1: a functor $P\to\Bdeloop{n}\operatorname{Tr}_1(Z)$ is determined by its values on top generators, for $Z=S$ and $Z=\ast$.}
Put $G=\Gen_n(P)$ and $B=P_{\leq n-1}$.
Since $P$ is free and $p\colon c_n\actto P$ is active (\lk{definition.3.1.1}{Definition\nobreakspace 3.1.1\null }), $G$ is finite and discrete (\lk{lemma.3.4.3}{Lemma\nobreakspace 3.4.3\null }), and
\[
  P\simeq B\mathop{\amalg}_{G\times\partial c_n}(G\times c_n)
\]
along the generator boundaries (\lk{definition.2.1.2}{Definition\nobreakspace 2.1.2\null }, \lk{corollary.2.4.1}{Corollary\nobreakspace 2.4.1\null }).
Since $0$ is the only invertible element of $\operatorname{Tr}_1(Z)$ (\lk{notation.17.2.6}{Notation\nobreakspace 17.2.6\null }), the $(n-1)$-truncation of $\Bdeloop{n}\operatorname{Tr}_1(Z)$ is terminal (\lk{section*.54}{Proposition\nobreakspace 1.1.24\null \nobreakspace\textup{{\textup  {(i)}}\null }}).
Hence the spaces of functors from $B$ and from $\partial c_n$ to $\Bdeloop{n}\operatorname{Tr}_1(Z)$ are contractible (\lk{section*.71}{Lemma\nobreakspace 1.1.29\null \nobreakspace\textup{{\textup  {(ii)}}\null }}, \lk{section*.72}{Lemma\nobreakspace 1.1.29\null \nobreakspace\textup{{\textup  {(iii)}}\null }}), and restriction to generators is an equivalence
\[
  \Map\bigl(P,\Bdeloop{n}\operatorname{Tr}_1(Z)\bigr)\xrightarrow{\;\simeq\;}\Map\bigl(G,\operatorname{Tr}_1(Z)\bigr)
\]
(\lk{lemma.1.1.9}{Lemma\nobreakspace 1.1.9\null }, \lk{definition.2.3.10}{Definition\nobreakspace 2.3.10\null }).

\emph{Step~2: exactly one top generator maps into $S$.}
Since $h$ is inert, it induces a map (\lk{theorem.17.2.41}{Theorem\nobreakspace 17.2.41\null }, \lk{theorem.2.6.2}{Theorem\nobreakspace 2.6.2\null })
\[
  G\longrightarrow\Gen_n\bigl(\Array^{\mathrm{cl}}(\FlagR{n})[r,k]\bigr)\simeq\cA_r\amalg S.
\]
Let $w\colon G\to\N$ have the value $0$ on generators over $\cA_r$ and $1$ on generators over $S$.
By \lk{lemma.2.4.14}{Lemma\nobreakspace 2.4.14\null }, $w$ extends to a functor $D_w\colon P\to\Bdeloop{n}\N$ with $(D_w)_*(p)=\deg_w(p)$ (\lk{definition.2.4.15}{Definition\nobreakspace 2.4.15\null }).
Let $\tau\colon\N\to\operatorname{Tr}_1(\ast)$ be the monoid map with $\tau(0)=0$, $\tau(1)=\ast$, and $\tau(d)=\infty$ for $d\geq2$.
By \lk{proposition.17.2.44}{Proposition\nobreakspace 17.2.44\null }, $g$ is $0$ on generators over $\cA_r$ and sends every generator over $S$ to its image in $S$.
So $\Bdeloop{n}\tau\circ D_w$ and the composite of $g$ with $\Bdeloop{n}\operatorname{Tr}_1(S)\to\Bdeloop{n}\operatorname{Tr}_1(\ast)$ agree on generators, and they agree by Step~1.
Evaluating both on the active mark $p$ gives
\[
  \ast=\tau\bigl(\deg_w(p)\bigr)=\tau\Bigl(\sum_{e\in G}w(e)\Bigr)
\]
by \lk{lemma.3.4.3}{Lemma\nobreakspace 3.4.3\null }.
Only $1\in\N$ maps to $\ast$, so exactly one generator $e_\star$ maps into $S$, and all others map into $\cA_r$.

\emph{Step~3: the image of $e_\star$ in $S$ is $g_*(p)$.}
Let $x\in S$ be the image of $e_\star$, and let $\tau_x\colon\N\to\operatorname{Tr}_1(\ast)\to\operatorname{Tr}_1(S)$ be $\tau$ followed by the map induced by $x\colon\ast\to S$.
The functors $g$ and $\Bdeloop{n}\tau_x\circ D_w$ agree on generators, with the value $x$ on $e_\star$ and $0$ on all others, so they agree by Step~1.
Evaluation on $p$ gives $g_*(p)\simeq\tau_x(1)=x$.
\end{proof}

\begin{lemma}[Substitution diagrams form a functor with a unique cluster generator]
\label{lem:emod-substitution-functor}
Let $n\geq1$, and use \lk{construction.17.3.1}{Construction\nobreakspace 17.3.1\null } and \lk{definition.17.3.2}{Definition\nobreakspace 17.3.2\null }.
\begin{enumerate}[label=\textup{(\roman*)}]
  \item\ilb{item:emod-substitution-functor-functoriality}
    Cartesian pullback along $p\colon\mathcal T\to\Delta^{\op}\times\Delta_{\inj}^{\op}$ composed with the transitions given by $\mathcal D$ on $p$-Cartesian morphisms defines a functor
    \[
      \operatorname{Subst}\colon\Delta^{\op}\times\Delta_{\inj}^{\op}\longrightarrow\Spa.
    \]
  \item\ilb{item:emod-substitution-functor-unique-generator}
    For all $a,b\geq0$, every $(F,\varphi)\in\operatorname{Subst}_{a,b}$, and every $(s,i,j)\in[a]\times T_b^{\geq0}$, there is a unique generator $e_\star\in\Gen_n(F(s,i,j))$ mapped into $\NestR{n}[a-s,i]$ by $\varphi_{s,i,j}$; all other top generators of $F(s,i,j)$ map into $\ArrayR{n}_{a-s}$.
\end{enumerate}
\end{lemma}
\begin{proof}[prf:emod-substitution-functor]
\emph{Assertion~\lk{section*.2181}{\textup{{\textup  {(i)}}\null }}.}
A morphism $(\alpha,\theta)\colon([a],[b];s,i,j)\to([a'],[b'];s',i',j')$ of $\mathcal T$ is $p$-Cartesian exactly when $\alpha(s')=s$, $\theta(i')=i$, and $\theta(j')=j$.
For a morphism $u=(\alpha,\theta)\colon([a],[b])\to([a'],[b'])$ of $\Delta^{\op}\times\Delta_{\inj}^{\op}$, put $R_u(s',i',j')=(\alpha(s'),\theta(i'),\theta(j'))$, and let $\delta_u\colon\mathcal D_{a,b}\circ R_u\to\mathcal D_{a',b'}$ be the image under $\mathcal D$ of the $p$-Cartesian morphisms over $u$.
The assignment $(F,\varphi)\mapsto(F\circ R_u,\delta_u\circ\varphi R_u)$ is functorial in $u$ because $p$-Cartesian morphisms compose.
It remains to check that it preserves the three conditions of \lk{definition.17.3.2}{Definition\nobreakspace 17.3.2\null }.

On every $p$-Cartesian morphism $(\alpha,\theta)$, we have $\bar\alpha(0)=0$, and $\bar\theta(i')=i$ when $i'\geq0$.
Hence $\mathcal D(\alpha,\theta)$ is inert in $\Free_n$, by \lk{lemma.17.2.43}{Lemma\nobreakspace 17.2.43\null } when $i'\geq0$ and by \lk{proposition.14.9.16}{Proposition\nobreakspace 14.9.16\null } when $i'=i=-1$.
Since inert functors are closed under composition (\lk{section*.84}{Proposition\nobreakspace 1.2.15\null \nobreakspace\textup{{\textup  {(ii)}}\null }}), all structural maps of the pullback are inert.
For $i'\geq0$, naturality of $\operatorname{extr}$ (\lk{proposition.17.2.44}{Proposition\nobreakspace 17.2.44\null }) shows that $\mathcal D(\alpha,\theta)$ acts on extracted values by the map $\operatorname{Tr}_1(\NestR{n}[a-s,i])\to\operatorname{Tr}_1(\NestR{n}[a'-s',i'])$, which preserves the summands of nested boxes.
On the mark of $F(s,i,j)$, this gives condition~\lk{section*.2178}{\textup{{\textup  {(3)}}\null }}.
If $i'=j'$, then $i=j$, and the generator of the atom $F(s,j,j)$ maps to a top generator (\lk{theorem.2.6.2}{Theorem\nobreakspace 2.6.2\null }) whose extracted value lies in $\NestR{n}[a'-s',j']$.
By \lk{theorem.17.2.41}{Theorem\nobreakspace 17.2.41\null } and \lk{proposition.17.2.44}{Proposition\nobreakspace 17.2.44\null }, this generator lies in the summand $\NestR{n}[a'-s',j']$, which gives condition~\lk{section*.2176}{\textup{{\textup  {(1)}}\null }}.
Condition~\lk{section*.2177}{\textup{{\textup  {(2)}}\null }} holds because $R_u$ is monotone and sends arrows with constant third coordinate to such arrows.

\emph{Assertion~\lk{section*.2182}{\textup{{\textup  {(ii)}}\null }}.}
The map $\varphi_{s,i,j}$ is inert, and the mark of the molecule $F(s,i,j)$ has total cluster degree~$1$ by condition~\lk{section*.2178}{\textup{{\textup  {(3)}}\null }}, so its extracted value lies in the summand $\NestR{n}[a-s,i]$.
The claim is therefore \lk{lemma.17.3.6}{Lemma\nobreakspace 17.3.6\null } with $r=a-s$ and $k=i$.
\end{proof}

\begin{lemma}[Punctured quotients of substitution diagrams are constant at $Q$]
\label{lem:emod-substitution-trivialization}
Let $n\geq1$ and $a,b\geq0$, and use \lk{notation.17.3.3}{Notation\nobreakspace 17.3.3\null } and \lk{notation.17.3.4}{Notation\nobreakspace 17.3.4\null }.
For every $(F,\varphi)\in\operatorname{Subst}_{a,b}$, the punctured quotient functor $\overline F\colon[a]\times T_b^{\geq0}\to(\Catn{n})_{/\Bdeloop{n}\operatorname{Tr}_1(\ast)}$ admits a contractibly unique functorial trivialization
\[
  \overline F\;\simeq\;\const(Q)
  \qquad\text{in }\Fun\bigl([a]\times T_b^{\geq0},\,(\Catn{n})_{/\Bdeloop{n}\operatorname{Tr}_1(\ast)}\bigr),
\]
natural in $([a],[b])\in\Delta^{\op}\times\Delta_{\inj}^{\op}$.
\end{lemma}
\begin{proof}[prf:emod-substitution-trivialization]
Fix $(F,\varphi)\in\operatorname{Subst}_{a,b}$ and $(s,i,j)\in[a]\times T_b^{\geq0}$.
Let $e_\star$ be the unique cluster generator of $F(s,i,j)$ (\lk{section*.2182}{Lemma\nobreakspace 17.3.7\null \nobreakspace\textup{{\textup  {(ii)}}\null }}), and let $F_{\neq\star}\in\Free_n$ be the sub-free-category on all generators of $F(s,i,j)$ other than $e_\star$.
By \lk{section*.225}{Lemma\nobreakspace 2.8.2\null \nobreakspace\textup{{\textup  {(i)}}\null }}, the molecule $F(s,i,j)\in\Free_n$ splits as a single-cell attachment
\[
  F(s,i,j)\;\simeq\;F_{\neq\star}\mathop{\amalg}_{\partial c_n} c_n=F_{\neq\star}[\partial e_\star].
\]
By \lk{proposition.17.2.44}{Proposition\nobreakspace 17.2.44\null }, the structural map $F(s,i,j)\to\Bdeloop{n}\operatorname{Tr}_1(\ast)$ sends $F_{\neq\star}$ to $0$ and $e_\star$ to $\ast\in\operatorname{Tr}_1(\ast)$.
Hence it factors through the degree grading $F(s,i,j)\to\Bdeloop{n}\N$ (\lk{lemma.2.3.21}{Lemma\nobreakspace 2.3.21\null }, \lk{theorem.2.3.22}{Theorem\nobreakspace 2.3.22\null }) followed by $\Bdeloop{n}\N\to\Bdeloop{n}\operatorname{Tr}_1(\ast)$.
Since $\N\to\operatorname{Tr}_1(\ast)$ has zero fibre $\{0\}$ (\lk{notation.17.2.6}{Notation\nobreakspace 17.2.6\null }), pulling back along $0\colon\{\bullet\}\to\Bdeloop{n}\operatorname{Tr}_1(\ast)$ gives
\[
  F^-(s,i,j)
  =F(s,i,j)\mathop{\times}_{\Bdeloop{n}\operatorname{Tr}_1(\ast)}\{\bullet\}
  \;\simeq\;
  F(s,i,j)\mathop{\times}_{\Bdeloop{n}\N}\{\bullet\}
  \;\simeq\;
  F_{\neq\star}.
\]
The first equivalence holds entrywise on array nerves (\lk{construction.2.3.6}{Construction\nobreakspace 2.3.6\null }, \lk{notation.17.2.6}{Notation\nobreakspace 17.2.6\null }), and the second is \lk{lemma.2.3.21}{Lemma\nobreakspace 2.3.21\null } at $k=n$ with \lk{theorem.2.3.22}{Theorem\nobreakspace 2.3.22\null }.
Thus $F(s,i,j)\simeq F^-(s,i,j)\amalg_{\partial c_n}c_n$.
Pasting pushout squares in $(\Catn{n})_{/\Bdeloop{n}\operatorname{Tr}_1(\ast)}$ yields
\[
  \overline F(s,i,j)
  =F(s,i,j)\mathop{\amalg}_{F^-(s,i,j)}\{\bullet\}
  \;\simeq\;
  c_n\mathop{\amalg}_{\partial c_n}\{\bullet\}
  =Q.
\]

By naturality of $\operatorname{extr}$ (\lk{proposition.17.2.44}{Proposition\nobreakspace 17.2.44\null }), the punctured quotient defines a functor $\overline F\colon[a]\times T_b^{\geq0}\to(\Catn{n})_{/\Bdeloop{n}\operatorname{Tr}_1(\ast)}$ compatible with $p$-Cartesian pullbacks.
Since $\overline F(s,i,j)\simeq Q$ for every $(s,i,j)\in[a]\times T_b^{\geq0}$ and $\operatorname{End}_{/\Bdeloop{n}\operatorname{Tr}_1(\ast)}(Q)\simeq\ast$ (\lk{lemma.17.3.5}{Lemma\nobreakspace 17.3.5\null }), every transition arrow in $[a]\times T_b^{\geq0}$ and every $p$-Cartesian pullback induces an equivalence on $\overline F$.
Hence $\overline F$ factors through the contractible $\infty$-groupoid spanned by $Q$ in $(\Catn{n})_{/\Bdeloop{n}\operatorname{Tr}_1(\ast)}$, yielding a contractibly unique functorial trivialization $\overline F\simeq\const(Q)$ over $[a]\times T_b^{\geq0}$, natural in $([a],[b])\in\Delta^{\op}\times\Delta_{\inj}^{\op}$.
\end{proof}

\begin{lemma}[Nested boxes are the limit of their suffix--prefix restrictions]
\label{lem:emod-nested-box-limit}
Let $n\geq1$ and $a,b\geq0$, and use \lk{construction.17.3.1}{Construction\nobreakspace 17.3.1\null }.
For every $0\leq s\leq a$ and $0\leq i\leq b$, define the suffix inclusion $\sigma_s\colon[a-s]\to[a]$, $m\mapsto s+m$, and the prefix inclusion $\iota_{i,b}\colon[i]\to[b]$, $r\mapsto r$.
Then for every $(\alpha\colon[a']\to[a],\theta\colon[b']\to[b])$ in $\Delta\times\Delta_{\inj}$ and every $p$-Cartesian morphism with $s=\alpha(s')$ and $i=\theta(i')$, we have the strict identities
\[
  \sigma_{\alpha(s')}\circ\bar\alpha=\alpha\circ\sigma_{s'},
  \qquad
  \iota_{\theta(i'),b}\circ\bar\theta=\theta\circ\iota_{i',b'}.
\]
The resulting map, natural in $([a],[b])\in\Delta^{\op}\times\Delta_{\inj}^{\op}$, whose $(s,i,j)$-component is $(\sigma_s,\iota_{i,b})^*$,
\[
  \NestR{n}[a,b]\xrightarrow{\;\simeq\;}
  \lim_{(s,i,j)\in[a]\times T_b^{\geq0}}\NestR{n}[a-s,i],
\]
is an equivalence, with inverse evaluation at $(0,b,b)$.
\end{lemma}
\begin{proof}[prf:emod-nested-box-limit]
Direct evaluation gives $\sigma_{\alpha(s')}(\bar\alpha(r))=\alpha(s')+(\alpha(s'+r)-\alpha(s'))=\alpha(s'+r)=\alpha(\sigma_{s'}(r))$ and $\iota_{\theta(i'),b}(\bar\theta(r))=\theta(r)=\theta(\iota_{i',b'}(r))$, establishing both strict identities.
The projection $q\colon[a]\times T_b^{\geq0}\to[a]\times[b]^{\op}$, $(s,i,j)\mapsto(s,i)$, has right adjoint $r(s,i)=(s,i,b)$, since $j\leq b$ throughout $T_b^{\geq0}$.
Hence $r^*\dashv q^*$ on $\Spa$-valued functors, so $q^*$ induces an equivalence on limits.
Since $(0,b)$ is initial in $[a]\times[b]^{\op}$, evaluation at $r(0,b)=(0,b,b)$ is inverse to the map whose $(s,i,j)$-component is $(\sigma_s,\iota_{i,b})^*$, and the two strict identities make this equivalence natural in $([a],[b])\in\Delta^{\op}\times\Delta_{\inj}^{\op}$.
\end{proof}

\begin{construction}[The substitution span]
\label{con:emod-substitution-bridge}
Let $n\geq1$ and $a,b\geq0$, and use \lk{definition.17.3.2}{Definition\nobreakspace 17.3.2\null }, \lk{notation.17.3.3}{Notation\nobreakspace 17.3.3\null }, and \lk{notation.17.3.4}{Notation\nobreakspace 17.3.4\null }.
For $(F,\varphi)\in\operatorname{Subst}_{a,b}$, the composite $\operatorname{extr}\circ\varphi_{s,i,j}\colon F(s,i,j)\to\Bdeloop{n}\operatorname{Tr}_1(\NestR{n}[a-s,i])$ (\lk{proposition.17.2.44}{Proposition\nobreakspace 17.2.44\null }) sends $F^-(s,i,j)$ to $0$, hence factors uniquely through $\overline F(s,i,j)\to\Bdeloop{n}\operatorname{Tr}_1(\NestR{n}[a-s,i])$ over $\Bdeloop{n}\operatorname{Tr}_1(\ast)$.
Precomposing with the contractibly unique trivialization $\const(Q)\xrightarrow{\simeq}\overline F$ of \lk{lemma.17.3.8}{Lemma\nobreakspace 17.3.8\null } defines the first leg of the \emph{substitution span} as the composite
\begin{equations*}[rL]
  \pr_1\colon\operatorname{Subst}_{a,b}
  &\longrightarrow
  \lim_{(s,i,j)\in[a]\times T_b^{\geq0}}
  \Map_{/\Bdeloop{n}\operatorname{Tr}_1(\ast)}\bigl(Q,\,\Bdeloop{n}\operatorname{Tr}_1(\NestR{n}[a-s,i])\bigr)\\
  &\xrightarrow{\;\simeq\;}
  \lim_{(s,i,j)\in[a]\times T_b^{\geq0}}\NestR{n}[a-s,i]
  \xrightarrow[\;\simeq\;]{\;\ev_{0,b,b}\;}
  \NestR{n}[a,b],
\end{equations*}
where the middle equivalence is induced by \lk{lemma.17.3.5}{Lemma\nobreakspace 17.3.5\null } and the final equivalence is inverse to \lk{lemma.17.3.9}{Lemma\nobreakspace 17.3.9\null }.
Define the second leg $\pr_2\colon\operatorname{Subst}_{a,b}\to\Fun([a]\times T_b,\Catn{n})^{\simeq}$ by $(F,\varphi)\mapsto F$.
\end{construction}

The following lemmas prepare the proof that both legs of the substitution span are equivalences (\lk{proposition.17.3.18}{Proposition\nobreakspace 17.3.18\null }).

\begin{notation}[Cells with one cluster]
\label{not:emod-one-cluster-cells}
Let $n\geq1$ and $a\geq0$.
For $k\geq-1$, write $C_{a,k}=\Array^{\mathrm{cl}}(\FlagR{n})[a,k]$ (\lk{construction.17.2.35}{Construction\nobreakspace 17.2.35\null }), so that $C_{a,-1}=\ArrayR{n}_a$.
For $-1\leq h\leq k$, write $q_{h,k}=\iota_{h,k}^*\colon C_{a,k}\to C_{a,h}$ for restriction along the prefix inclusion $[h]\to[k]$ of \lk{construction.17.3.1}{Construction\nobreakspace 17.3.1\null }.
For $k\geq0$, write $\Map^{\text{1-}\star}(c_n,C_{a,k})\subseteq\Map(c_n,C_{a,k})$ for the union of path components of cells with exactly one cluster (\lk{lemma.17.2.8}{Lemma\nobreakspace 17.2.8\null }), and
\[
  \gamma_k\colon\NestR{n}[a,k]\longrightarrow\Map^{\text{1-}\star}(c_n,C_{a,k})
\]
for the cluster generator map of \lk{construction.17.2.36}{Construction\nobreakspace 17.2.36\null }.
\end{notation}

\begin{lemma}[Restriction of cluster generators]
\label{lem:emod-one-cluster-cells}
Let $n\geq1$ and $a\geq0$, and use \lk{notation.17.3.11}{Notation\nobreakspace 17.3.11\null }.
\begin{enumerate}[label=\textup{(\roman*)}]
  \item\ilb{item:emod-one-cluster-cells-directed}
    For every $k\geq0$ and every $\alpha\colon[a']\to[a]$ in $\Delta$, we have $(\alpha^*)_*\circ\gamma_k\simeq\gamma_k\circ\alpha^*$, naturally in $\alpha$.
  \item\ilb{item:emod-one-cluster-cells-fixed}
    For $-1\leq h\leq k$, the map $q_{h,k}$ restricts to the identity on the arrays without clusters $\ArrayR{n}_a$ (\lk{section*.2165}{Lemma\nobreakspace 17.2.38\null \nobreakspace\textup{{\textup  {(i)}}\null }}) and on the common $(n-1)$-truncation $\ArrayR{n-1}_a$ of $C_{a,k}$ and $C_{a,h}$.
  \item\ilb{item:emod-one-cluster-cells-equivalences}
    The maps
    \[
      \begin{aligned}
        (q_{0,1})_*\gamma_1&\colon\NestR{n}[a,1]\longrightarrow\Map^{\text{1-}\star}(c_n,C_{a,0}),\\
        (q_{-1,0})_*\gamma_0&\colon\NestR{n}[a,0]\longrightarrow\Map(c_n,\ArrayR{n}_a)
      \end{aligned}
    \]
    are equivalences over $\Map(\partial c_n,\ArrayR{n-1}_a)$.
\end{enumerate}
\end{lemma}
\begin{proof}[prf:emod-one-cluster-cells]
\emph{Assertion~\lk{section*.2186}{\textup{{\textup  {(i)}}\null }}.}
All maps in \lk{construction.17.2.36}{Construction\nobreakspace 17.2.36\null } are natural in $[a]\in\Delta^{\op}$, since $\Theta$ and $u_k$ commute strictly with all directed operators (\lk{lemma.17.2.9}{Lemma\nobreakspace 17.2.9\null }, \lk{lemma.17.1.45}{Lemma\nobreakspace 17.1.45\null }).

\emph{Assertion~\lk{section*.2187}{\textup{{\textup  {(ii)}}\null }}.}
Prefix restriction keeps the grid and the family and restricts only the box chains of the clusters (\lk{lemma.17.2.5}{Lemma\nobreakspace 17.2.5\null }), so it is the identity on arrays without clusters.
By \lk{theorem.14.9.14}{Theorem\nobreakspace 14.9.14\null }, \lk{theorem.17.2.41}{Theorem\nobreakspace 17.2.41\null }, and \lk{corollary.2.3.24}{Corollary\nobreakspace 2.3.24\null }, $\ArrayR{n}_a\to C_{a,k}$ is an equivalence on $(n-1)$-truncations, which are $\ArrayR{n-1}_a$.

\emph{Assertion~\lk{section*.2188}{\textup{{\textup  {(iii)}}\null }}.}
By \lk{lemma.17.2.9}{Lemma\nobreakspace 17.2.9\null } and \lk{proposition.17.1.27}{Proposition\nobreakspace 17.1.27\null }, $\Theta$ and the inclusion $\sNest^I_{a,k+1}\subseteq\sNest_{a,k+1}$ induce an equivalence
\[
  J_k\colon\Map^{\text{1-}\star}(c_n,C_{a,k})\simeq\abs{(\arrCl{n}{a}{k}{1^n})^{(1)}}\xrightarrow{\;\simeq\;}\NestR{n}[a,k+1],
\]
and $J_k\circ\gamma_k\simeq\abs{u_k}$ by \lk{construction.17.2.36}{Construction\nobreakspace 17.2.36\null }.
Under $\Theta$, the prefix inclusion $[0]\to[1]$ corresponds to the operator $[1]\to[2]$ that omits~$1$ (\lk{lemma.17.2.9}{Lemma\nobreakspace 17.2.9\null }).
Hence $J_0\circ(q_{0,1})_*\gamma_1\simeq\abs{d_1u_1}$, which is homotopic to the identity by \lk{lemma.17.1.48}{Lemma\nobreakspace 17.1.48\null }.
By \lk{lemma.17.2.37}{Lemma\nobreakspace 17.2.37\null } at $k=0$, the second map is the equivalence $\NestR{n}[a,0]\simeq\PastR{n}_a\simeq\Map(c_n,\ArrayR{n}_a)$.
Both maps lie over $\Map(\partial c_n,\ArrayR{n-1}_a)$ by Assertion~\lk{section*.2187}{\textup{{\textup  {(ii)}}\null }}.
\end{proof}

\begin{notation}[Deletion of top generators]
\label{not:emod-generator-deletion}
Let $n\geq1$, let $D\in\Free_n$, and let $H\subseteq\Gen_n(D)$ be a union of path components.
Write $\deg_H\colon D\to\Bdeloop{n}\N$ for the functor with the value $1$ on $H$ and $0$ on $\Gen_n(D)\setminus H$ (\lk{lemma.2.4.14}{Lemma\nobreakspace 2.4.14\null }), and put
\[
  D^{-H}=D\mathop{\times}_{\Bdeloop{n}\N}\{\bullet\}.
\]
\end{notation}

\begin{lemma}[Deleting top generators]
\label{lem:emod-generator-deletion}
Let $n\geq1$, and use \lk{notation.17.3.13}{Notation\nobreakspace 17.3.13\null } and \lk{notation.17.3.11}{Notation\nobreakspace 17.3.11\null }.
\begin{enumerate}[label=\textup{(\roman*)}]
  \item\ilb{item:emod-generator-deletion-free}
    For every $D\in\Free_n$ and every union of path components $H\subseteq\Gen_n(D)$, the category $D^{-H}$ is free with top generators $\Gen_n(D)\setminus H$, the functor $D^{-H}\to D$ is inert, and $D\simeq D^{-H}\amalg_{H\times\partial c_n}(H\times c_n)$.
  \item\ilb{item:emod-generator-deletion-functorial}
    Let $D\colon K\to\Free_n$ be a functor from a small $\infty$-category, and let $H(\kappa)\subseteq\Gen_n(D(\kappa))$ be unions of path components such that $\deg_{H(\kappa')}\circ D(f)\simeq\deg_{H(\kappa)}$ for every $f\colon\kappa\to\kappa'$ in $K$.
    Then the degrees $\deg_{H(\kappa)}$ assemble uniquely up to contractible choice into a natural transformation $\deg_H\colon D\to\const(\Bdeloop{n}\N)$, whose pointwise zero fibre is a functor $D^{-H}\colon K\to\Free_n$ with a natural transformation $D^{-H}\to D$.
  \item\ilb{item:emod-generator-deletion-clusters}
    Let $k\geq0$, write $C_{\bullet,k}\colon\Delta^{\op}\to\Free_n$ (\lk{corollary.17.2.42}{Corollary\nobreakspace 17.2.42\null }), and let $\tau\colon\N\to\operatorname{Tr}_1(\ast)$ be the monoid map with $\tau(0)=0$, $\tau(1)=\ast$, and $\tau(m)=\infty$ for $m\geq2$ (\lk{notation.17.2.6}{Notation\nobreakspace 17.2.6\null }).
    The degrees $d_{\mathrm{cl},a,k}=\deg_{\NestR{n}[a,k]}\colon C_{a,k}\to\Bdeloop{n}\N$ assemble uniquely up to contractible choice into a natural transformation $d_{\mathrm{cl}}\colon C_{\bullet,k}\to\const(\Bdeloop{n}\N)$ in $\Fun(\Delta^{\op},\Catn{n})$, and $\Bdeloop{n}\tau\circ d_{\mathrm{cl}}$ agrees with $\operatorname{extr}$ followed by $\Bdeloop{n}\operatorname{Tr}_1(\NestR{n}[\bullet,k]\to\ast)$ (\lk{proposition.17.2.44}{Proposition\nobreakspace 17.2.44\null }).
    The pointwise zero fibre of $d_{\mathrm{cl}}$ is a natural transformation $i_\varnothing\colon\ArrayR{n}_\bullet\to C_{\bullet,k}$ in $\Fun(\Delta^{\op},\Free_n)$ with $q_{-1,k}\circ i_\varnothing\simeq\id_{\ArrayR{n}_\bullet}$ whose component at each $[a]$ is the empty-cluster inclusion of \lk{section*.2165}{Lemma\nobreakspace 17.2.38\null \nobreakspace\textup{{\textup  {(i)}}\null }}.
    Let $K$ be a small $\infty$-category, let $\alpha\colon K\to\Delta^{\op}$ be a functor with values $\alpha(\kappa)=[a_\kappa]$, and let $\psi\colon P\to C_{\bullet,k}\circ\alpha$ be a natural transformation in $\Fun(K,\Catn{n})$ with inert components.
    Then $P$ takes values in $\Free_n$, and for every $\kappa\in K$ the subspace $H(\kappa)\subseteq\Gen_n(P(\kappa))$ of generators mapped by $\psi_\kappa$ into $\NestR{n}[a_\kappa,k]$ is a union of path components satisfying $d_{\mathrm{cl},a_\kappa,k}\circ\psi_\kappa\simeq\deg_{H(\kappa)}$.
    For every morphism $f\colon\kappa\to\kappa'$ in $K$, one has $\deg_{H(\kappa')}\circ P(f)\simeq\deg_{H(\kappa)}$.
    Moreover, $\psi$ restricts to a natural transformation with inert components
    \[
      P^{-H}\;\simeq\;P\mathop{\times}_{C_{\bullet,k}\circ\alpha}(\ArrayR{n}_\bullet\circ\alpha)\longrightarrow\ArrayR{n}_\bullet\circ\alpha
    \]
    in $\Fun(K,\Free_n)$, naturally in $\psi$ in the full subcategory of $\Fun(K,\Catn{n})_{/(C_{\bullet,k}\circ\alpha)}$ spanned by transformations with inert components.
    In particular, for every $a\geq0$ and every inert functor $\psi\colon P\inertto C_{a,k}$, we have $P\in\Free_n$ and $\psi$ restricts to an inert functor $P^{-H}\simeq P\times_{C_{a,k}}\ArrayR{n}_a\inertto\ArrayR{n}_a$, naturally in $\psi$.
\end{enumerate}
\end{lemma}
\begin{proof}[prf:emod-generator-deletion]
\emph{Assertion~\lk{section*.2190}{\textup{{\textup  {(i)}}\null }}.}
Let $D'$ be the free category obtained from $D_{\leq n-1}$ by attaching only the generators in $\Gen_n(D)\setminus H$.
By \lk{definition.2.1.2}{Definition\nobreakspace 2.1.2\null } and pasting of pushouts, $D\simeq D'\amalg_{H\times\partial c_n}(H\times c_n)$, and $D'\to D$ is inert (\lk{section*.227}{Lemma\nobreakspace 2.8.2\null \nobreakspace\textup{{\textup  {(iii)}}\null }}).
The attachment grading $D\to\Bdeloop{n}\N$ of this presentation is $0$ on $D'$ and $1$ on $H$, and its zero fibre is $D'$ (\lk{construction.2.3.20}{Construction\nobreakspace 2.3.20\null }, \lk{lemma.2.3.21}{Lemma\nobreakspace 2.3.21\null } at $k=n$, \lk{theorem.2.3.22}{Theorem\nobreakspace 2.3.22\null }).
By uniqueness in \lk{lemma.2.4.14}{Lemma\nobreakspace 2.4.14\null }, this grading is $\deg_H$, so $D^{-H}\simeq D'$.

\emph{Assertion~\lk{section*.2191}{\textup{{\textup  {(ii)}}\null }}.}
By \lk{lemma.2.4.14}{Lemma\nobreakspace 2.4.14\null }, the space $\Map(D(\kappa),\Bdeloop{n}\N)\simeq\Map(\Gen_n(D(\kappa)),\N)$ is discrete for every $\kappa\in K$.
Hence the mapping space
\[
  \Map_{\Fun(K,\Catn{n})}\bigl(D,\,\const(\Bdeloop{n}\N)\bigr)
  \;\simeq\;
  \lim_{\kappa\in K^{\op}}\Map\bigl(D(\kappa),\,\Bdeloop{n}\N\bigr)
\]
is a limit of discrete spaces, hence discrete.
Because $\deg_{H(\kappa')}\circ D(f)\simeq\deg_{H(\kappa)}$ for every $f\colon\kappa\to\kappa'$ in $K$, the degrees $\deg_{H(\kappa)}$ assemble uniquely up to contractible choice into a natural transformation $\deg_H\colon D\to\const(\Bdeloop{n}\N)$.
Its pointwise zero fibre is $D^{-H}$, which takes values in $\Free_n$ by Assertion~\lk{section*.2190}{\textup{{\textup  {(i)}}\null }}.

\emph{Assertion~\lk{section*.2192}{\textup{{\textup  {(iii)}}\null }}.}
For each $a\geq0$, write $\epsilon_{a,k}\colon C_{a,k}\to\Bdeloop{n}\operatorname{Tr}_1(\ast)$ for $\operatorname{extr}$ followed by $\Bdeloop{n}\operatorname{Tr}_1(\NestR{n}[a,k]\to\ast)$ (\lk{proposition.17.2.44}{Proposition\nobreakspace 17.2.44\null }).
By \lk{theorem.17.2.41}{Theorem\nobreakspace 17.2.41\null } and \lk{definition.2.1.1}{Definition\nobreakspace 2.1.1\null }, $C_{a,k}\simeq\ArrayR{n-1}_a\amalg_{G_a\times\partial c_n}(G_a\times c_n)$ with $G_a=\cA_a\amalg\NestR{n}[a,k]$ and $\ArrayR{n-1}_a\in\Catn{n-1}$.
Since $0$ is the only invertible element of $\operatorname{Tr}_1(\ast)$ (\lk{notation.17.2.6}{Notation\nobreakspace 17.2.6\null }), we have $(\Bdeloop{n}\operatorname{Tr}_1(\ast))_{\leq n-1}\simeq\{\bullet\}$ (\lk{section*.54}{Proposition\nobreakspace 1.1.24\null \nobreakspace\textup{{\textup  {(i)}}\null }}).
Hence the spaces of functors from $\ArrayR{n-1}_a$ and $\partial c_n$ to $\Bdeloop{n}\operatorname{Tr}_1(\ast)$ are contractible (\lk{section*.71}{Lemma\nobreakspace 1.1.29\null \nobreakspace\textup{{\textup  {(ii)}}\null }}, \lk{section*.72}{Lemma\nobreakspace 1.1.29\null \nobreakspace\textup{{\textup  {(iii)}}\null }}), and restriction to top generators is an equivalence
\[
  \Map\bigl(C_{a,k},\,\Bdeloop{n}\operatorname{Tr}_1(\ast)\bigr)
  \xrightarrow{\;\simeq\;}
  \Map_{\Spa}\bigl(G_a,\,\operatorname{Tr}_1(\ast)\bigr)
\]
(\lk{lemma.1.1.9}{Lemma\nobreakspace 1.1.9\null }, \lk{definition.2.3.10}{Definition\nobreakspace 2.3.10\null }), which is discrete because $\operatorname{Tr}_1(\ast)$ is discrete.
Both $\Bdeloop{n}\tau\circ d_{\mathrm{cl},a,k}$ and $\epsilon_{a,k}$ take the value $0$ on $\cA_a$ and $\ast$ on $\NestR{n}[a,k]$ (\lk{proposition.17.2.44}{Proposition\nobreakspace 17.2.44\null }), so $\Bdeloop{n}\tau\circ d_{\mathrm{cl},a,k}\simeq\epsilon_{a,k}$.

Let $\beta\colon[a']\to[a]$ be a morphism in $\Delta$.
By naturality of $\operatorname{extr}$ (\lk{proposition.17.2.44}{Proposition\nobreakspace 17.2.44\null }), we have
\[
  \Bdeloop{n}\tau\circ d_{\mathrm{cl},a',k}\circ\beta^*
  \;\simeq\;
  \epsilon_{a',k}\circ\beta^*
  \;\simeq\;
  \epsilon_{a,k}
  \;\simeq\;
  \Bdeloop{n}\tau\circ d_{\mathrm{cl},a,k}.
\]
Because the fibres of $\tau\colon\N\to\operatorname{Tr}_1(\ast)$ over $0$ and $\ast$ are $\{0\}$ and $\{1\}$, evaluating on every generator in $G_a=\cA_a\amalg\NestR{n}[a,k]$ shows that $d_{\mathrm{cl},a',k}\circ\beta^*$ and $d_{\mathrm{cl},a,k}$ induce the same map $G_a\to\N$.
By uniqueness in \lk{lemma.2.4.14}{Lemma\nobreakspace 2.4.14\null }, $d_{\mathrm{cl},a',k}\circ\beta^*\simeq d_{\mathrm{cl},a,k}$.
Assertion~\lk{section*.2191}{\textup{{\textup  {(ii)}}\null }} therefore assembles the degrees $d_{\mathrm{cl},a,k}$ uniquely up to contractible choice into a natural transformation $d_{\mathrm{cl}}\colon C_{\bullet,k}\to\const(\Bdeloop{n}\N)$ in $\Fun(\Delta^{\op},\Catn{n})$.
Since $\Map_{\Fun(\Delta^{\op},\Catn{n})}(C_{\bullet,k},\const(\Bdeloop{n}\operatorname{Tr}_1(\ast)))\simeq\lim_{[a]\in\Delta}\Map(C_{a,k},\Bdeloop{n}\operatorname{Tr}_1(\ast))$ is discrete, the pointwise equivalences $\Bdeloop{n}\tau\circ d_{\mathrm{cl},a,k}\simeq\epsilon_{a,k}$ give $\Bdeloop{n}\tau\circ d_{\mathrm{cl}}\simeq\epsilon_{\bullet,k}$ in $\Fun(\Delta^{\op},\Catn{n})$.

Let $j\colon Z_k\to C_{\bullet,k}$ in $\Fun(\Delta^{\op},\Free_n)$ be the pointwise zero fibre of $d_{\mathrm{cl}}$ given by Assertion~\lk{section*.2191}{\textup{{\textup  {(ii)}}\null }}.
At each $[a]\in\Delta^{\op}$, Assertion~\lk{section*.2190}{\textup{{\textup  {(i)}}\null }} and \lk{theorem.17.2.41}{Theorem\nobreakspace 17.2.41\null } provide an equivalence $e_a\colon\ArrayR{n}_a\xrightarrow{\simeq}Z_k(a)$ such that $j_a\circ e_a\simeq i_{\varnothing,a}$, where $i_{\varnothing,a}\colon\ArrayR{n}_a\to C_{a,k}$ is the empty-cluster inclusion of \lk{section*.2165}{Lemma\nobreakspace 17.2.38\null \nobreakspace\textup{{\textup  {(i)}}\null }}.
Because $q_{-1,k}\colon C_{\bullet,k}\to\ArrayR{n}_\bullet$ is a natural transformation in $\Fun(\Delta^{\op},\Free_n)$ (\lk{corollary.17.2.42}{Corollary\nobreakspace 17.2.42\null }) with $q_{-1,k}\circ j_a\circ e_a\simeq q_{-1,k}\circ i_{\varnothing,a}\simeq\id_{\ArrayR{n}_a}$ (\lk{section*.2165}{Lemma\nobreakspace 17.2.38\null \nobreakspace\textup{{\textup  {(i)}}\null }}), the composite $q_{-1,k}\circ j\colon Z_k\to\ArrayR{n}_\bullet$ is a pointwise equivalence, hence an equivalence in $\Fun(\Delta^{\op},\Free_n)$ whose inverse at $[a]$ is $e_a$.
The natural transformation $i_\varnothing=j\circ(q_{-1,k}\circ j)^{-1}\colon\ArrayR{n}_\bullet\to C_{\bullet,k}$ in $\Fun(\Delta^{\op},\Free_n)$ therefore satisfies $q_{-1,k}\circ i_\varnothing\simeq\id_{\ArrayR{n}_\bullet}$, has component $j_a\circ e_a\simeq i_{\varnothing,a}$ at each $[a]$, and fits into a cartesian square in $\Fun(\Delta^{\op},\Catn{n})$,
\[
  \dg{173}{142.23923pt}{29.14438pt}{29.70355pt}
\]

Now let $K$ be a small $\infty$-category, let $\alpha\colon K\to\Delta^{\op}$ be a functor with $\alpha(\kappa)=[a_\kappa]$, and let $\psi\colon P\to C_{\bullet,k}\circ\alpha$ be a natural transformation in $\Fun(K,\Catn{n})$ with inert components.
For every $\kappa\in K$, since $C_{a_\kappa,k}\in\Free_n$ (\lk{theorem.17.2.41}{Theorem\nobreakspace 17.2.41\null }) and $\psi_\kappa\colon P(\kappa)\inertto C_{a_\kappa,k}$ is inert, we have $P(\kappa)\simeq\Supp(\psi_\kappa)\in\Free_n$ (\lk{corollary.2.6.8}{Corollary\nobreakspace 2.6.8\null }, \lk{theorem.2.6.7}{Theorem\nobreakspace 2.6.7\null }), so $P$ takes values in $\Free_n$.
By \lk{theorem.2.6.2}{Theorem\nobreakspace 2.6.2\null }, $\psi_\kappa$ is a map of computads and induces a map on top generators
\[
  \Gen_n(\psi_\kappa)\colon\Gen_n\bigl(P(\kappa)\bigr)\longrightarrow\Gen_n(C_{a_\kappa,k})\simeq\cA_{a_\kappa}\amalg\NestR{n}[a_\kappa,k]
\]
(\lk{theorem.17.2.41}{Theorem\nobreakspace 17.2.41\null }).
Since $\NestR{n}[a_\kappa,k]$ is a union of path components of $\Gen_n(C_{a_\kappa,k})$, its preimage $H(\kappa)=\Gen_n(\psi_\kappa)^{-1}(\NestR{n}[a_\kappa,k])$ is a union of path components of $\Gen_n(P(\kappa))$.
On top generators of $P(\kappa)$, $d_{\mathrm{cl},a_\kappa,k}\circ\psi_\kappa$ takes the value $1$ on $H(\kappa)$ and $0$ on $\Gen_n(P(\kappa))\setminus H(\kappa)$, so $d_{\mathrm{cl},a_\kappa,k}\circ\psi_\kappa\simeq\deg_{H(\kappa)}$ by uniqueness in \lk{lemma.2.4.14}{Lemma\nobreakspace 2.4.14\null }.
For every morphism $f\colon\kappa\to\kappa'$ in $K$, naturality of $\psi$ and $d_{\mathrm{cl}}$ yields the equivalences
\[
  \deg_{H(\kappa')}\circ P(f)
  \;\simeq\;d_{\mathrm{cl},a_{\kappa'},k}\circ\psi_{\kappa'}\circ P(f)
  \;\simeq\;d_{\mathrm{cl},a_{\kappa'},k}\circ C_{\bullet,k}\bigl(\alpha(f)\bigr)\circ\psi_\kappa
  \;\simeq\;d_{\mathrm{cl},a_\kappa,k}\circ\psi_\kappa
  \;\simeq\;\deg_{H(\kappa)}.
\]
By uniqueness in Assertion~\lk{section*.2191}{\textup{{\textup  {(ii)}}\null }}, $(d_{\mathrm{cl}}\circ\alpha)\circ\psi$ identifies uniquely with $\deg_H\colon P\to\const(\Bdeloop{n}\N)$.

Precomposing the cartesian square above with $\alpha$ yields the right-hand cartesian square in $\Fun(K,\Catn{n})$,
\[
  \dg{174}{312.13623pt}{27.03831pt}{28.74521pt}
\]
Pullback along $i_\varnothing\circ\alpha$ defines a functor $\Fun(K,\Catn{n})_{/(C_{\bullet,k}\circ\alpha)}\to\Fun(K,\Catn{n})_{/(\ArrayR{n}_\bullet\circ\alpha)}$ that, by pullback pasting along the right-hand cartesian square, is naturally equivalent over $\Fun(K,\Catn{n})$ to taking the zero fibre of $(d_{\mathrm{cl}}\circ\alpha)\circ(-)$.
On the full subcategory spanned by transformations $\psi\colon P\to C_{\bullet,k}\circ\alpha$ with inert components, $(d_{\mathrm{cl}}\circ\alpha)\circ\psi$ identifies uniquely with $\deg_H$ by discreteness of $\Map_{\Fun(K,\Catn{n})}(P,\const(\Bdeloop{n}\N))$ (Assertion~\lk{section*.2191}{\textup{{\textup  {(ii)}}\null }}), so pasting gives an equivalence $P^{-H}\simeq P\times_{C_{\bullet,k}\circ\alpha}(\ArrayR{n}_\bullet\circ\alpha)$ over $P$ and a restricted map $P^{-H}\to\ArrayR{n}_\bullet\circ\alpha$ in $\Fun(K,\Free_n)$, naturally in $\psi$.
The components of $P^{-H}\to\ArrayR{n}_\bullet\circ\alpha$ are inert as pointwise base changes of the inert components of $\psi$ (\lk{section*.85}{Proposition\nobreakspace 1.2.15\null \nobreakspace\textup{{\textup  {(iii)}}\null }}).
Specializing to $K=\ast$ and $\alpha(\ast)=[a]$ gives the final statement.
\end{proof}

\begin{lemma}[A chain has a unique inert map to the arrays]
\label{lem:emod-chain-array-labels}
Let $n\geq1$ and $a\geq0$, and let $\ArrayR{n}_{a-\bullet}\colon[a]\to\Free_n$ be the functor $s\mapsto\ArrayR{n}_{a-s}$ whose transitions are restriction along the suffix inclusions $[a-s']\to[a-s]$.
For every functor $D\colon[a]\to\Free_n$, the space
\[
  \Map^{\Inert}_{\Fun([a],\Catn{n})}\bigl(D,\,\ArrayR{n}_{a-\bullet}\bigr)
\]
of natural transformations with inert components is contractible.
\end{lemma}
\begin{proof}[prf:emod-chain-array-labels]
By \lk{section*.2028}{Theorem\nobreakspace 15.4.2\null \nobreakspace\textup{{\textup  {(i)}}\null }} and \lk{theorem.9.3.9}{Theorem\nobreakspace 9.3.9\null }, every face $d_0\colon\ArrayR{n}_k\to\ArrayR{n}_{k-1}$ with $k\geq0$ is cofree, where $\ArrayR{n}_{-1}=\{\bullet\}$.
So for every $X\in\Free_n$, composition with $d_0$ is an equivalence (\lk{definition.9.1.1}{Definition\nobreakspace 9.1.1\null })
\[
  \Map^{\Inert}(X,\ArrayR{n}_k)\xrightarrow{\;\simeq\;}\Map(X,\ArrayR{n}_{k-1}).
\]
For $0\leq t\leq a$, let $L_t$ be the space of natural transformations $D\to\ArrayR{n}_{a-\bullet}$ over $\{t<\cdots<a\}\subseteq[a]$ with inert components.
We prove $L_t\simeq\ast$ by descending induction on $t$.
For $t=a$, the equivalence at $k=0$ gives $L_a\simeq\Map(D(a),\{\bullet\})\simeq\ast$.
Let $t<a$ and $\lambda\in L_{t+1}$.
The poset $\{t<\cdots<a\}$ is freely composed of $\{t<t+1\}$ and $\{t+1<\cdots<a\}$.
An extension of $\lambda$ to $L_t$ is therefore an inert functor $D(t)\to\ArrayR{n}_{a-t}$ together with an identification of its composite with $d_0$ and $\lambda_{t+1}\circ D(t\to t+1)$.
These extensions form a fibre of the equivalence above at $k=a-t$, so $L_t\to L_{t+1}$ is an equivalence and $L_t\simeq\ast$.
\end{proof}

\begin{definition}[Labelled rows and zigzags]
\label{def:emod-labelled-rows}
Let $n\geq1$, $a,b\geq0$, and $x\in\NestR{n}[a,b]$.
A \emph{labelled row} over $x$ consists of a functor $F_0\colon T_b\to\Catn{n}$ and a natural transformation $\varphi_0\colon F_0\to\mathcal D_{a,b}|_{\{0\}\times T_b}$ (\lk{construction.17.3.1}{Construction\nobreakspace 17.3.1\null }) that satisfy the conditions of \lk{definition.17.3.2}{Definition\nobreakspace 17.3.2\null } for $s=0$, with an identification of the image in $\NestR{n}[a,b]$ of the generator of the atom $F_0(b,b)$ with $x$.
A \emph{labelled zigzag} over $x$ consists of the same data on the zigzag poset $Z_b\subseteq T_b$ (\lk{definition.7.1.25}{Definition\nobreakspace 7.1.25\null }).
\end{definition}

\begin{lemma}[Labelled rows are unique]
\label{lem:emod-labelled-rows}
Let $n\geq1$, $a,b\geq0$, and $x\in\NestR{n}[a,b]$ (\lk{definition.17.3.16}{Definition\nobreakspace 17.3.16\null }).
\begin{enumerate}[label=\textup{(\roman*)}]
  \item\ilb{item:emod-labelled-rows-zigzag}
    The space of labelled zigzags over $x$ is contractible, and the underlying functor of a labelled zigzag is a zigzag
    \[
      Y_0\xleftarrow{\ t_0\ }A_0\xrightarrow{\ u_1\ }S_1\xleftarrow{\ t_1\ }A_1\xrightarrow{\ u_2\ }\cdots\xrightarrow{\ u_b\ }S_b\xleftarrow{\ t_b\ }A_b
    \]
    of frames $t_j$ and inert functors $u_j$.
  \item\ilb{item:emod-labelled-rows-extension}
    The left Kan extension of a labelled zigzag over $x$ to $T_b$, with its induced natural transformation, is a labelled row over $x$, and every labelled row over $x$ arises in this way.
    In particular, the space of labelled rows over $x$ is contractible, and their underlying functors lie in $\Nest_{n,b}$ (\lk{definition.7.1.26}{Definition\nobreakspace 7.1.26\null }).
\end{enumerate}
\end{lemma}
\begin{proof}[prf:emod-labelled-rows]
Use \lk{notation.17.3.11}{Notation\nobreakspace 17.3.11\null }, so that $\varphi_{0,i,j}$ is a functor $F_0(i,j)\to C_{a,i}$.

\emph{Assertion~\lk{section*.2195}{\textup{{\textup  {(i)}}\null }}.}
Put $x_j=d_{\mathrm{last}}^{b-j}x\in\NestR{n}[a,j]$ for $0\leq j\leq b$.
We determine a labelled zigzag over $x$ up to contractible choice by descending induction from $j=b$ to $0$:
\begin{itemize}
  \item \emph{Base at $(b,b)$:} $A_b=F_0(b,b)$ and its label $\varphi_{0,b,b}$ are the unique $(\Act,\Inert)$ factorization of $\gamma_b(x)\colon c_n\to C_{a,b}$ (\lk{section*.88}{Proposition\nobreakspace 1.2.15\null \nobreakspace\textup{{\textup  {(vi)}}\null }}), and $A_b$ is an atom (\lk{proposition.3.3.4}{Proposition\nobreakspace 3.3.4\null }).
  \item \emph{Leftward edge $(j,j)\to(j-1,j)$ ($b\geq j\geq0$):} $t_j\colon A_j\actto S_j=F_0(j-1,j)$ and $\varphi_{0,j-1,j}$ are the unique $(\Act,\Inert)$ factorization of $q_{j-1,j}\circ\varphi_{0,j,j}$.
    The category $S_j$ is free (\lk{corollary.2.6.8}{Corollary\nobreakspace 2.6.8\null }), so it is a molecule with mark $p_j=t_j(a_j)$, where $a_j$ is the mark of $A_j$.
    Since $q_{j-1,j}$ is the identity on $(n-1)$-truncations (\lk{section*.2187}{Lemma\nobreakspace 17.3.12\null \nobreakspace\textup{{\textup  {(ii)}}\null }}), the composite $(A_j)_{\leq n-1}\to S_j\to C_{a,j-1}$ is inert (\lk{corollary.2.6.9}{Corollary\nobreakspace 2.6.9\null }), and so is $(A_j)_{\leq n-1}\to S_j$ by cancellation (\lk{section*.86}{Proposition\nobreakspace 1.2.15\null \nobreakspace\textup{{\textup  {(iv)}}\null }}).
    Hence the boundaries of $a_j$ and $p_j$ have the same support, so $t_j$ is a frame (\lk{definition.3.1.10}{Definition\nobreakspace 3.1.10\null }, \lk{definition.7.1.2}{Definition\nobreakspace 7.1.2\null }).
    At $j=0$, this is the frame $t_0\colon A_0\to Y_0=F_0(-1,0)$.

    For $j\geq1$, naturality of $\operatorname{extr}$ along $\iota_{j-1,j}$ (\lk{proposition.17.2.44}{Proposition\nobreakspace 17.2.44\null }) shows that the extracted value of $p_j$ is $d_{\mathrm{last}}(x_j)=x_{j-1}$.
    By \lk{lemma.17.3.6}{Lemma\nobreakspace 17.3.6\null }, $S_j$ has a unique top generator $e_j$ mapped into $\NestR{n}[a,j-1]$, and $e_j$ maps to $x_{j-1}$.
  \item \emph{Rightward edge $(j-1,j-1)\to(j-1,j)$ ($b\geq j\geq1$):} since $\mathcal D_{a,b}$ is constant on this edge, $\varphi_{0,j-1,j-1}\simeq\varphi_{0,j-1,j}\circ u_j$ for the functor $u_j\colon A_{j-1}\to S_j$, which is inert by cancellation (\lk{section*.86}{Proposition\nobreakspace 1.2.15\null \nobreakspace\textup{{\textup  {(iv)}}\null }}).
    By \lk{lemma.3.4.5}{Lemma\nobreakspace 3.4.5\null }, \lk{section*.88}{Proposition\nobreakspace 1.2.15\null \nobreakspace\textup{{\textup  {(vi)}}\null }}, and \lk{proposition.3.3.4}{Proposition\nobreakspace 3.3.4\null }, pairs $(A,u)$ consisting of an $n$-atom $A$ and an inert functor $u\colon A\inertto S_j$ form the finite discrete space $\Gen_n(S_j)$ (\lk{lemma.3.4.3}{Lemma\nobreakspace 3.4.3\null }).
    The condition that the generator of $A_{j-1}$ maps into $\NestR{n}[a,j-1]$ selects $e_j$, so $A_{j-1}$ has the label $x_{j-1}$.
\end{itemize}
Since $Z_b$ has no composable nonidentity arrows, these data determine the labelled zigzag.
Hence the space of labelled zigzags over $x$ is contractible.

\emph{Assertion~\lk{section*.2196}{\textup{{\textup  {(ii)}}\null }}.}
For a labelled zigzag, the left Kan extension $F'_0$ of $F_0$ to $T_b$ lies in $\Nest_{n,b}$ (\lk{lemma.7.1.29}{Lemma\nobreakspace 7.1.29\null }), and $\varphi_0$ extends uniquely to a natural transformation $\varphi'_0\colon F'_0\to\mathcal D_{a,b}|_{\{0\}\times T_b}$.
We show by induction on $j-i$ that its components are inert.
For $j-i\leq1$, this is the inert condition on labelled zigzags.
For $j-i\geq2$, put $X=F'_0(i,j-1)$ and let $S_j^-$ be the category $S_j$ with $e_j$ deleted.
By~\lk{section*.666}{\textup{{\textup  {(1)}}\null }} of \lk{definition.7.1.26}{Definition\nobreakspace 7.1.26\null } and \lk{proposition.7.1.8}{Proposition\nobreakspace 7.1.8\null }, there is a pushout of computads
\[
  F'_0(i,j)\simeq S_j^-\mathop{\amalg}_{(A_{j-1})_{\leq n-1}}X.
\]
On $X$, the component $\varphi'_{0,i,j}$ is the functor $\varphi'_{0,i,j-1}$, which is inert by induction.
On $S_j^-$, the functor $\varphi_{0,j-1,j}$ takes values in arrays without clusters and is inert (\lk{section*.2192}{Lemma\nobreakspace 17.3.14\null \nobreakspace\textup{{\textup  {(iii)}}\null }}), and $q_{i,j-1}$ fixes these arrays (\lk{section*.2187}{Lemma\nobreakspace 17.3.12\null \nobreakspace\textup{{\textup  {(ii)}}\null }}).
Hence $\varphi'_{0,i,j}$ is a map of computads on both parts of the pushout, so it is inert (\lk{theorem.2.6.2}{Theorem\nobreakspace 2.6.2\null }, \lk{lemma.2.1.7}{Lemma\nobreakspace 2.1.7\null }).

The frames $A_j\to F'_0(i,j)$ make every $F'_0(i,j)$ a molecule, and the transitions at fixed $j$ are active by cancellation.
For $i\geq0$, the extracted value of the mark of $F'_0(i,j)$ is $d_{\mathrm{last}}^{j-i}x_j=x_i$ by naturality of $\operatorname{extr}$ along $\iota_{i,j}$, so the mark has total cluster degree~$1$.
Thus $(F'_0,\varphi'_0)$ is a labelled row.
Conversely, for every labelled row $(F_0,\varphi_0)$, the comparison $F'_0(i,j)\to F_0(i,j)$ from the left Kan extension of $F_0|_{Z_b}$ is compatible with the active functors from $A_j$ and with the inert functors to $C_{a,i}$.
Hence it is active and inert, so it is an equivalence (\lk{section*.86}{Proposition\nobreakspace 1.2.15\null \nobreakspace\textup{{\textup  {(iv)}}\null }}, \lk{section*.87}{Proposition\nobreakspace 1.2.15\null \nobreakspace\textup{{\textup  {(v)}}\null }}).
So restriction to $Z_b$ is an equivalence from labelled rows to labelled zigzags, and Assertion~\lk{section*.2195}{\textup{{\textup  {(i)}}\null }} gives the claim.
\end{proof}

\needspace{8\baselineskip}
\begin{proposition}[Both legs of the substitution span are equivalences]
\label{prop:emod-substitution-span-equivalences}
Let $n\geq1$.
The maps $\pr_1$ and $\pr_2$ of \lk{construction.17.3.10}{Construction\nobreakspace 17.3.10\null } assemble into a span in $\Fun(\Delta^{\op}\times\Delta_{\inj}^{\op},\Spa)$,
\[
  \NestR{n}\big|_{\Delta^{\op}\times\Delta_{\inj}^{\op}}
  \xleftarrow{\;\pr_1\;}
  \operatorname{Subst}
  \xrightarrow{\;\pr_2\;}
  \Fun([\bullet]\times T_\bullet,\Catn{n})^{\simeq}.
\]
In this span, the map $\pr_1$ is an equivalence onto $\NestR{n}|_{\Delta^{\op}\times\Delta_{\inj}^{\op}}$, and $\pr_2$ is an equivalence onto the subfunctor $\Nest_n|_{\Delta^{\op}\times\Delta_{\inj}^{\op}}\subseteq\Fun([\bullet]\times T_\bullet,\Catn{n})^{\simeq}$ (\lk{definition.7.1.27}{Definition\nobreakspace 7.1.27\null }).
Moreover, at nesting degree $b=0$, the composite $\pr_2\circ\pr_1^{-1}$ identifies with the Compact Moduli equivalence $\mol\colon\PastR{n}_\bullet\xrightarrow{\simeq}(\Mol_n)_\bullet=\Nest_n[\bullet,0]$ (\lk{theorem.15.4.2}{Theorem\nobreakspace 15.4.2\null }).
\end{proposition}
\begin{proof}[prf:emod-substitution-span-equivalences]
Use \lk{notation.17.3.11}{Notation\nobreakspace 17.3.11\null }, so that $\varphi_{s,i,j}$ is a functor $F(s,i,j)\to C_{a-s,i}$ for every $(F,\varphi)\in\operatorname{Subst}_{a,b}$.

\emph{Step~1: the span is natural.}
By \lk{proposition.17.2.44}{Proposition\nobreakspace 17.2.44\null }, \lk{lemma.17.3.8}{Lemma\nobreakspace 17.3.8\null }, and \lk{lemma.17.3.5}{Lemma\nobreakspace 17.3.5\null }, the first two maps in the composite defining $\pr_1$ are natural in $([a],[b])\in\Delta^{\op}\times\Delta_{\inj}^{\op}$.
By \lk{lemma.17.3.9}{Lemma\nobreakspace 17.3.9\null }, the third map $\ev_{0,b,b}$ is also natural in $([a],[b])$.
Hence $\pr_1$ is a morphism in $\Fun(\Delta^{\op}\times\Delta_{\inj}^{\op},\Spa)$.
Forgetting $\varphi$ is compatible with $p$-Cartesian pullbacks (\lk{section*.2181}{Lemma\nobreakspace 17.3.7\null \nobreakspace\textup{{\textup  {(i)}}\null }}), so $\pr_2$ is a morphism in $\Fun(\Delta^{\op}\times\Delta_{\inj}^{\op},\Spa)$ as well.

\emph{Step~2: $\pr_1$ is an equivalence and $\pr_2$ takes values in $\Nest_n$.}
Let $x\in\NestR{n}[a,b]$, let $(F_0,\varphi_0)$ be a labelled row over $x$ (\lk{definition.17.3.16}{Definition\nobreakspace 17.3.16\null }), and let $\sigma_s\colon[a-s]\to[a]$ be the suffix inclusion of \lk{lemma.17.3.9}{Lemma\nobreakspace 17.3.9\null }.
Functorial $(\Act,\Inert)$ factorization (\lk{section*.88}{Proposition\nobreakspace 1.2.15\null \nobreakspace\textup{{\textup  {(vi)}}\null }}) of the composites
\[
  F_0(i,j)\xrightarrow{\;\varphi_{0,i,j}\;}C_{a,i}\xrightarrow{\;\sigma_s^*\;}C_{a-s,i}
\]
gives active functors $F_0(i,j)\actto F(s,i,j)$ and inert functors $\varphi_{s,i,j}\colon F(s,i,j)\inertto C_{a-s,i}$, and $F(0,i,j)=F_0(i,j)$.
We check that $(F,\varphi)$ lies in $\operatorname{Subst}_{a,b}$.
Every $F(s,i,j)$ is free (\lk{corollary.2.6.8}{Corollary\nobreakspace 2.6.8\null }) and is a molecule with the image of the mark of $F_0(i,j)$.
Transitions at fixed $j$ are active by cancellation, because their composites with the active functors from $F_0(i,j)$ are active.
At $i=j$, the mark of $F(s,j,j)$ maps to $\sigma_s^*\gamma_j(y)\simeq\gamma_j(\sigma_s^*y)$, where $y\in\NestR{n}[a,j]$ is the image of the generator of $F_0(j,j)$ (\lk{section*.2186}{Lemma\nobreakspace 17.3.12\null \nobreakspace\textup{{\textup  {(i)}}\null }}), so $F(s,j,j)$ is an atom whose generator maps into $\NestR{n}[a-s,j]$ (\lk{proposition.3.3.4}{Proposition\nobreakspace 3.3.4\null }).
For $i\geq0$, naturality of $\operatorname{extr}$ along $\sigma_s$ shows that the mark of $F(s,i,j)$ has total cluster degree~$1$.

Conversely, let $(F,\varphi)\in\operatorname{Subst}_{a,b}$ with $\pr_1(F,\varphi)$ identified with $x$.
Its restriction to $s=0$ is a labelled row over $x$.
The functors $F(0,i,j)\to F(s,i,j)$ are active by~\lk{section*.2177}{\textup{{\textup  {(2)}}\null }} of \lk{definition.17.3.2}{Definition\nobreakspace 17.3.2\null } and $\varphi_{s,i,j}$ is inert, so $(F,\varphi)$ is the factorization above.
Hence restriction to $s=0$ identifies $\fib_x(\pr_1)$ with the space of labelled rows over $x$, which is contractible by \lk{section*.2196}{Lemma\nobreakspace 17.3.17\null \nobreakspace\textup{{\textup  {(ii)}}\null }}, and $\pr_1$ is an equivalence.

For every $s$, the restriction of $(F,\varphi)$ to $\{s\}\times T_b$ is a labelled row over an element of $\NestR{n}[a-s,b]$, so it lies in $\Nest_{n,b}$ (\lk{section*.2196}{Lemma\nobreakspace 17.3.17\null \nobreakspace\textup{{\textup  {(ii)}}\null }}).
The active functors $F(s,j,j)\to F(s',j,j)$ preserve the marks of the atoms (\lk{lemma.3.4.5}{Lemma\nobreakspace 3.4.5\null }).
So $F\in\Nest_n[a,b]$ (\lk{definition.7.1.27}{Definition\nobreakspace 7.1.27\null }), and $\pr_2$ takes values in $\Nest_n$.

\emph{Step~3: $\pr_2$ is an equivalence in degree $b=0$, and $\pr_2\circ\pr_1^{-1}$ is $\mol$.}
Let $(F,\varphi)\in\operatorname{Subst}_{a,0}$ with $\pr_1(F,\varphi)=x\in\NestR{n}[a,0]$.
By \lk{lemma.7.1.30}{Lemma\nobreakspace 7.1.30\null }, $\pr_2(F,\varphi)$ is the chain of molecules $F(s,-1,0)$, marked by the image of the mark of $F(s,0,0)$.
Since this mark is active and $\varphi_{s,-1,0}$ is inert, $F(s,-1,0)$ is the marked support of the $n$-cell $\sigma_s^*(q_{-1,0})_*\gamma_0(x)$ of $\ArrayR{n}_{a-s}$.
So $\pr_2(F,\varphi)$ is the support chain of $(q_{-1,0})_*\gamma_0(x)\in\Map(c_n,\ArrayR{n}_a)$ (\lk{construction.15.4.1}{Construction\nobreakspace 15.4.1\null }), and this cell is $x\in\NestR{n}[a,0]\simeq\PastR{n}_a$ by \lk{lemma.17.2.37}{Lemma\nobreakspace 17.2.37\null }.
The identification is natural in $[a]$, because the operators $\bar\alpha$ of \lk{construction.17.3.1}{Construction\nobreakspace 17.3.1\null } fix $0$ and therefore act by inert functors on the arrays (\lk{proposition.14.9.16}{Proposition\nobreakspace 14.9.16\null }, \lk{theorem.9.3.6}{Theorem\nobreakspace 9.3.6\null }).
Hence $\pr_2\circ\pr_1^{-1}$ is $\mol\colon\PastR{n}_\bullet\xrightarrow{\simeq}(\Mol_n)_\bullet=\Nest_n[\bullet,0]$ (\lk{theorem.15.4.2}{Theorem\nobreakspace 15.4.2\null }), and $\pr_2$ is an equivalence at $b=0$.

\emph{Step~4: for $b=1$, the fibre of $\pr_2$ is a pullback.}
Put $\Fun_a=\Fun([a],\Catn{n})$, and let $F\in\Nest_n[a,1]$ be given by the zigzag
\[
  Y\xleftarrow{\;t_0\;}A_0\xrightarrow{\;u\;}S\xleftarrow{\;t_1\;}A_1
\]
in $\Fun_a$ (\lk{section*.670}{Lemma\nobreakspace 7.1.29\null \nobreakspace\textup{{\textup  {(ii)}}\null }}).
For $j\in\{0,1\}$, let $a_j\colon\const(c_n)\to A_j$ be the marks of the atoms (\lk{section*.654}{Lemma\nobreakspace 7.1.19\null \nobreakspace\textup{{\textup  {(ii)}}\null }}) and put $B_j=(A_j)_{\leq n-1}$, so that
\begin{equation}\label{eq:emod-substitution-atom-presentation}
  A_j\simeq B_j\mathop{\amalg}_{\const(\partial c_n)}\const(c_n)
\end{equation}
(\lk{definition.3.3.1}{Definition\nobreakspace 3.3.1\null }, \lk{corollary.2.3.24}{Corollary\nobreakspace 2.3.24\null }).
Put $e=u(a_0)$ and $p=t_1(a_1)$.
Since $0$ is initial in $[a]$, a map from $\const(c_n)$ or $\const(\partial c_n)$ to a diagram $U\in\Fun_a$ is the same as a map to $U(0)$.

Write $C_{a-\bullet,i}\in\Fun_a$ for the diagram $s\mapsto C_{a-s,i}$ with suffix transitions.
Let $M$ be the space of natural transformations $\lambda\colon S\to C_{a-\bullet,0}$ that have inert components and send, for every $s$, $e_s$ to a cluster generator and $p_s$ to a cell with exactly one cluster.
Let $N$ be the space of natural transformations $A_0\to\ArrayR{n}_{a-\bullet}$ whose restriction to $B_0$ has inert components.
We claim that there is a cartesian square in $\Spa$
\[
  \dg{175}{169.41357pt}{27.74657pt}{29.85971pt}
  \qquad
  \rho(\lambda)=q_{-1,0}\circ\lambda\circ u.
\]
The map $t_0^*$ takes values in $N$ because $t_0|_{B_0}$ is inert (\lk{proposition.7.1.8}{Proposition\nobreakspace 7.1.8\null }), and $\rho$ does because $q_{-1,0}$ is the identity on $(n-1)$-truncations.

Since $F$ is left Kan extended from $[a]\times Z_1$, a natural transformation $\varphi\colon F\to\mathcal D_{a,1}$ is determined by its restriction to $[a]\times Z_1$.
By \lk{section*.2196}{Lemma\nobreakspace 17.3.17\null \nobreakspace\textup{{\textup  {(ii)}}\null }} in every row, the component at $(s,-1,1)$ is inert if the restriction to $\{s\}\times Z_1$ is a labelled zigzag.
Condition~\lk{section*.2177}{\textup{{\textup  {(2)}}\null }} of \lk{definition.17.3.2}{Definition\nobreakspace 17.3.2\null } holds for $F$ because the frames and the marks $a_j$ are compatible with the transitions.
So $\fib_F(\pr_2)$ is the space of labels on the four terms of the zigzag that satisfy conditions~\lk{section*.2176}{\textup{{\textup  {(1)}}\null }} and~\lk{section*.2178}{\textup{{\textup  {(3)}}\null }}.
The label $\lambda$ of $S$ determines the label $\lambda\circ u$ of $A_0$, and the conditions on both hold if and only if $\lambda\in M$.
The label of $Y$ is an inert transformation whose composite with $t_0$ is $\rho(\lambda)$.

It remains to show that the labels of $A_1$ over a given $\lambda$ form a contractible space.
Such a label $\psi\colon A_1\to C_{a-\bullet,1}$ is a lift of $\lambda\circ t_1$ along $q_{0,1}$.
On $B_1$, the transformation $\lambda\circ t_1$ has inert components and a unique lift, because $q_{0,1}$ is the identity on $(n-1)$-truncations.
By~\lk{equation.17.4}{Equation\nobreakspace 17.4\null }, the remaining datum is a lift of the cell $\lambda(p_0)$ along the equivalence $(q_{0,1})_*\gamma_1\colon\NestR{n}[a,1]\to\Map^{\text{1-}\star}(c_n,C_{a,0})$ over $\Map(\partial c_n,\ArrayR{n-1}_a)$ (\lk{section*.2188}{Lemma\nobreakspace 17.3.12\null \nobreakspace\textup{{\textup  {(iii)}}\null }}), and the space of these lifts is contractible.
The resulting $\psi$ sends the generator of $A_1(s)$ to a cluster generator for every $s$ (\lk{section*.2186}{Lemma\nobreakspace 17.3.12\null \nobreakspace\textup{{\textup  {(i)}}\null }}), so its components are inert (\lk{theorem.2.6.2}{Theorem\nobreakspace 2.6.2\null }).
This proves the claim.

\emph{Step~5: $\pr_2$ is an equivalence in degree $b=1$.}
We first delete the generators $e_s$ from $S$.
For $s\leq s'$, the transition $f\colon S(s)\to S(s')$ sends $p_s$ to $p_{s'}$ and $e_s$ to $e_{s'}$.
By \lk{lemma.3.4.3}{Lemma\nobreakspace 3.4.3\null } and \lk{section*.186}{Lemma\nobreakspace 2.4.16\null \nobreakspace\textup{{\textup  {(iii)}}\null }},
\[
  1=\deg_{\{e_{s'}\}}(p_{s'})=\sum_{g\in\Gen_n(S(s))}\deg_{\{e_{s'}\}}(f(g)),
  \qquad
  \deg_{\{e_{s'}\}}(f(e_s))=1.
\]
All other summands therefore vanish, so $\deg_{\{e_{s'}\}}\circ f\simeq\deg_{\{e_s\}}$, and deletion gives a diagram $S^-\in\Fun([a],\Free_n)$ over $S$ (\lk{section*.2191}{Lemma\nobreakspace 17.3.14\null \nobreakspace\textup{{\textup  {(ii)}}\null }}).
The degree $\deg_{\{e_s\}}$ vanishes on $B_0(s)$, which has dimension at most $n-1$.
So $u|_{B_0}$ factors through a transformation $r\colon B_0\to S^-$, which has inert components, and
\begin{equation}\label{eq:emod-substitution-puncture-presentation}
  S\simeq S^-\mathop{\amalg}_{B_0}A_0\simeq S^-\mathop{\amalg}_{\const(\partial c_n)}\const(c_n)
\end{equation}
by \lk{proposition.7.1.8}{Proposition\nobreakspace 7.1.8\null } and~\lk{equation.17.4}{Equation\nobreakspace 17.4\null }.

Let $\alpha_a\colon[a]\to\Delta^{\op}$ be the functor sending $s\mapsto[a-s]$ and $(s\leq s')$ to the suffix inclusion $[a-s']\to[a-s]$, so that $C_{a-\bullet,0}=C_{\bullet,0}\circ\alpha_a$ and $\ArrayR{n}_{a-\bullet}=\ArrayR{n}_\bullet\circ\alpha_a$.
Precomposing the cartesian square of \lk{section*.2192}{Lemma\nobreakspace 17.3.14\null \nobreakspace\textup{{\textup  {(iii)}}\null }} at $k=0$ with $\alpha_a$ yields natural transformations $i_\varnothing\colon\ArrayR{n}_{a-\bullet}\to C_{a-\bullet,0}$ and $d_{\mathrm{cl}}\colon C_{a-\bullet,0}\to\const(\Bdeloop{n}\N)$ in $\Fun_a$ with $q_{-1,0}\circ i_\varnothing\simeq\id_{\ArrayR{n}_{a-\bullet}}$ and $\ArrayR{n}_{a-\bullet}\simeq C_{a-\bullet,0}\times_{\const(\Bdeloop{n}\N)}\const(\{\bullet\})$.
Applying $\Map_{\Fun_a}(S^-,-)$ produces a cartesian square in $\Spa$ and hence the equivalence
\[
  \Map_{\Fun_a}\bigl(S^-,\,\ArrayR{n}_{a-\bullet}\bigr)
  \;\xrightarrow{\;\simeq\;}\;
  \Map_{\Fun_a}\bigl(S^-,\,C_{a-\bullet,0}\bigr)
  \mathop{\times}_{\Map_{\Fun_a}(S^-,\,\const(\Bdeloop{n}\N))}
  \{\bullet\}.
\]
Since $S^-\in\Fun([a],\Free_n)$, the space $\Map_{\Fun_a}(S^-,\const(\Bdeloop{n}\N))\simeq\lim_{s\in[a]^{\op}}\Map(S^-(s),\Bdeloop{n}\N)$ is a limit of discrete spaces (\lk{lemma.2.4.14}{Lemma\nobreakspace 2.4.14\null }), hence discrete.
Therefore $(i_\varnothing)_*\colon\Map_{\Fun_a}(S^-,\ArrayR{n}_{a-\bullet})\to\Map_{\Fun_a}(S^-,C_{a-\bullet,0})$ is a monomorphism of spaces onto the union of path components of transformations $\mu\colon S^-\to C_{a-\bullet,0}$ satisfying $d_{\mathrm{cl},a-s,0}\circ\mu_s\simeq0$ for every $s\in[a]$.
Because each component $\ArrayR{n}_{a-s}\inertto C_{a-s,0}$ of $i_\varnothing$ is inert (\lk{section*.2190}{Lemma\nobreakspace 17.3.14\null \nobreakspace\textup{{\textup  {(i)}}\null }}, \lk{theorem.17.2.41}{Theorem\nobreakspace 17.2.41\null }), composition and right cancellation of inert functors (\lk{section*.84}{Proposition\nobreakspace 1.2.15\null \nobreakspace\textup{{\textup  {(ii)}}\null }}, \lk{section*.86}{Proposition\nobreakspace 1.2.15\null \nobreakspace\textup{{\textup  {(iv)}}\null }}) imply that $(i_\varnothing)_*$ restricts to a monomorphism
\[
  (i_\varnothing)_*\colon
  \Map_{\Fun_a}^{\Inert}\bigl(S^-,\,\ArrayR{n}_{a-\bullet}\bigr)
  \longrightarrow
  \Map_{\Fun_a}\bigl(S^-,\,C_{a-\bullet,0}\bigr)
\]
onto the union of path components of transformations $\mu\colon S^-\to C_{a-\bullet,0}$ with inert components satisfying $d_{\mathrm{cl},a-s,0}\circ\mu_s\simeq0$ for every $s\in[a]$.

Write $\times_\partial$ for the fibre product over $\Map(\partial c_n,\ArrayR{n-1}_a)\simeq\Map(\partial c_n,\ArrayR{n}_a)\simeq\Map(\partial c_n,C_{a,0})$ (\lk{section*.2187}{Lemma\nobreakspace 17.3.12\null \nobreakspace\textup{{\textup  {(ii)}}\null }}, \lk{section*.72}{Lemma\nobreakspace 1.1.29\null \nobreakspace\textup{{\textup  {(iii)}}\null }}).
By \lk{section*.2167}{Lemma\nobreakspace 17.2.38\null \nobreakspace\textup{{\textup  {(iii)}}\null }} and \lk{section*.2168}{Lemma\nobreakspace 17.2.38\null \nobreakspace\textup{{\textup  {(iv)}}\null }}, $\gamma_0\colon\NestR{n}[a,0]\to\Map(c_n,C_{a,0})$ is a monomorphism of spaces over $\Map(\partial c_n,\ArrayR{n-1}_a)$ onto the union of path components of cluster generators.
Taking the fibre product of the two monomorphisms $(i_\varnothing)_*$ and $\gamma_0$ over $\Map(\partial c_n,\ArrayR{n-1}_a)$ and combining with the pushout equivalence of~\lk{equation.17.5}{Equation\nobreakspace 17.5\null } yields a monomorphism of spaces
\begin{align*}
  \Phi\colon
  \Map_{\Fun_a}^{\Inert}\bigl(S^-,\,\ArrayR{n}_{a-\bullet}\bigr)\times_{\partial}\NestR{n}[a,0]
  &\longrightarrow
  \Map_{\Fun_a}\bigl(S^-,\,C_{a-\bullet,0}\bigr)\times_{\partial}\Map(c_n,\,C_{a,0})\\
  &\;\simeq\;
  \Map_{\Fun_a}(S,\,C_{a-\bullet,0}).
\end{align*}
We verify that the union of path components in the image of $\Phi$ is $M$.
Let $\lambda\in M$.
Fix $s\in[a]$.
Applying \lk{lemma.17.3.6}{Lemma\nobreakspace 17.3.6\null } to the molecule $(S(s),p_s)$ and the inert functor $\lambda_s$ shows that $e_s$ is the unique top generator of $S(s)$ that $\lambda_s$ maps into $\NestR{n}[a-s,0]$.
Because $S^-(s)\to S(s)$ is inert with top generators $\Gen_n(S(s))\setminus\{e_s\}$ (\lk{section*.2190}{Lemma\nobreakspace 17.3.14\null \nobreakspace\textup{{\textup  {(i)}}\null }}), the restriction $\lambda_s|_{S^-(s)}$ is inert (\lk{section*.84}{Proposition\nobreakspace 1.2.15\null \nobreakspace\textup{{\textup  {(ii)}}\null }}) and factors through the component $\ArrayR{n}_{a-s}\to C_{a-s,0}$ of $i_\varnothing$ (\lk{section*.2192}{Lemma\nobreakspace 17.3.14\null \nobreakspace\textup{{\textup  {(iii)}}\null }}), so $d_{\mathrm{cl},a-s,0}\circ(\lambda_s|_{S^-(s)})\simeq0$.
Since this holds for every $s\in[a]$ and $\lambda_0(e_0)$ is a cluster generator, $\lambda$ lies in the image of $\Phi$.
Conversely, let $\lambda\in\Map_{\Fun_a}(S,C_{a-\bullet,0})$ lie in the image of $\Phi$, with $\lambda_0(e_0)\simeq\gamma_0(z)$ for $z\in\NestR{n}[a,0]$.
Fix $s\in[a]$.
By \lk{section*.2186}{Lemma\nobreakspace 17.3.12\null \nobreakspace\textup{{\textup  {(i)}}\null }}, $\lambda_s(e_s)\simeq(\sigma_s^*)_*\gamma_0(z)\simeq\gamma_0(\sigma_s^*z)$ is a cluster generator in $\NestR{n}[a-s,0]$.
Because $\lambda_s|_{S^-(s)}$ and $r_s\colon B_0(s)\to S^-(s)$ are inert, $\lambda_s|_{B_0(s)}$ is inert (\lk{section*.84}{Proposition\nobreakspace 1.2.15\null \nobreakspace\textup{{\textup  {(ii)}}\null }}), and hence $\lambda_s|_{A_0(s)}\colon A_0(s)\to C_{a-s,0}$ is inert (\lk{theorem.2.3.25}{Theorem\nobreakspace 2.3.25\null }, \lk{theorem.2.6.2}{Theorem\nobreakspace 2.6.2\null }).
Since $S(s)\simeq S^-(s)\amalg_{B_0(s)}A_0(s)$ is a pushout of computads (\lk{proposition.7.1.8}{Proposition\nobreakspace 7.1.8\null }), $\lambda_s$ is a map of computads on both factors and is therefore inert (\lk{theorem.2.6.2}{Theorem\nobreakspace 2.6.2\null }, \lk{lemma.2.1.7}{Lemma\nobreakspace 2.1.7\null }).
Its top generators are $\Gen_n(S^-(s))\amalg\{e_s\}$ (\lk{section*.2190}{Lemma\nobreakspace 17.3.14\null \nobreakspace\textup{{\textup  {(i)}}\null }}), and since $d_{\mathrm{cl},a-s,0}$ vanishes on $\lambda_s|_{S^-(s)}$ while $\lambda_s(e_s)\in\NestR{n}[a-s,0]$, \lk{section*.2192}{Lemma\nobreakspace 17.3.14\null \nobreakspace\textup{{\textup  {(iii)}}\null }} gives $d_{\mathrm{cl},a-s,0}\circ\lambda_s\simeq\deg_{\{e_s\}}$.
For the monoid map $\tau\colon\N\to\operatorname{Tr}_1(\ast)$ with $\tau(0)=0$, $\tau(1)=\ast$, and $\tau(m)=\infty$ for $m\geq2$ (\lk{notation.17.2.6}{Notation\nobreakspace 17.2.6\null }), composing $d_{\mathrm{cl},a-s,0}\circ\lambda_s\simeq\deg_{\{e_s\}}$ with $\Bdeloop{n}\tau$ (\lk{section*.2192}{Lemma\nobreakspace 17.3.14\null \nobreakspace\textup{{\textup  {(iii)}}\null }}) and evaluating on the active mark $p_s$ gives total cluster degree $\tau(\deg_{\{e_s\}}(p_s))=\tau(1)=\ast$ (\lk{lemma.3.4.3}{Lemma\nobreakspace 3.4.3\null }, \lk{proposition.17.2.44}{Proposition\nobreakspace 17.2.44\null }), so $\lambda_s(p_s)$ has exactly one cluster (\lk{construction.17.2.7}{Construction\nobreakspace 17.2.7\null }, \lk{notation.17.3.11}{Notation\nobreakspace 17.3.11\null }).
Since this holds for every $s\in[a]$, we have $\lambda\in M$, and hence $\Phi$ restricts to an equivalence onto $M$.

Together with the pushout equivalence for $N$ from~\lk{equation.17.4}{Equation\nobreakspace 17.4\null } and the identity $q_{-1,0}\circ i_\varnothing\simeq\id_{\ArrayR{n}_{a-\bullet}}$ in $\Fun_a$ (\lk{section*.2192}{Lemma\nobreakspace 17.3.14\null \nobreakspace\textup{{\textup  {(iii)}}\null }}), $\Phi$ fits into a commutative square in $\Spa$,
\[
  \dg{176}{282.7987pt}{29.17375pt}{29.17375pt}
\]
The map $r^*$ is an equivalence between contractible spaces by \lk{lemma.17.3.15}{Lemma\nobreakspace 17.3.15\null }, and $(q_{-1,0})_*\gamma_0$ is an equivalence over $\Map(\partial c_n,\ArrayR{n-1}_a)$ by \lk{section*.2188}{Lemma\nobreakspace 17.3.12\null \nobreakspace\textup{{\textup  {(iii)}}\null }}.
Therefore $\rho$ is an equivalence.
Since $\Map_{\Fun_a}^{\Inert}(Y,\ArrayR{n}_{a-\bullet})$ is contractible by \lk{lemma.17.3.15}{Lemma\nobreakspace 17.3.15\null }, the cartesian square of Step~4 gives $\fib_F(\pr_2)\simeq\ast$, so $\pr_2$ is an equivalence at $b=1$.

\emph{Step~6: $\pr_2$ is an equivalence in every nesting degree.}
For $b\geq2$, both $\NestR{n}[a,\bullet]$ (\lk{proposition.17.1.47}{Proposition\nobreakspace 17.1.47\null }) and $\Nest_n[a,\bullet]$ (\lk{section*.673}{Proposition\nobreakspace 7.1.31\null \nobreakspace\textup{{\textup  {(i)}}\null }}) satisfy the nesting Segal condition, and $\pr_2\circ\pr_1^{-1}$ is natural in $[b]$ by Step~1.
Induction on $b$ therefore shows that, for all $a,b\geq0$, $\pr_2$ is an equivalence onto $\Nest_n[a,b]$.
\end{proof}

\begin{definition}[The semi-simplicial comparison $\Xi_n^{\mathrm{semi}}$]
\label{def:emod-xi-semi}
Let $n\geq0$, and set $\mathcal C=\Fun(\Delta^{\op},\Spa)$.
For $n\geq1$, define the equivalence in $\Cat_{\mathrm{nu}}(\mathcal C)$
\[
  \Xi_n^{\mathrm{semi}}=\pr_2\circ\pr_1^{-1}\colon\NestR{n}\big|_{\Delta^{\op}\times\Delta_{\inj}^{\op}}\xrightarrow{\;\simeq\;}\Nest_n\big|_{\Delta^{\op}\times\Delta_{\inj}^{\op}}
\]
(\lk{proposition.17.1.47}{Proposition\nobreakspace 17.1.47\null }, \lk{proposition.17.3.18}{Proposition\nobreakspace 17.3.18\null }).
For $n=0$, put $\Nest_0=\const(\ast)\colon\Delta^{\op}\times\Delta^{\op}\to\Spa$.
Since $\NestR{0}$ is also constant at the terminal space (\lk{definition.17.1.21}{Definition\nobreakspace 17.1.21\null }), let $\Xi_0^{\mathrm{semi}}$ be the unique equivalence between them.
\end{definition}

\needspace{6\baselineskip}
\begin{theorem}[The Nested Box Theorem]
\label{thm:emod-nested-boxes}
For every $n\geq0$, the non-unital category object $\NestR{n}|_{\Delta^{\op}\times\Delta_{\inj}^{\op}}$ lies in $\Cat_{\mathrm{qu}}(\Fun(\Delta^{\op},\Spa))$ and extends uniquely up to contractible choice to a factorization double $\infty$-category $\NestR{n}\in\mathsf{DblCat}^{\mathrm{OF}}_\infty$ (\lk{definition.7.1.37}{Definition\nobreakspace 7.1.37\null }).
Moreover, the semi-simplicial equivalence $\Xi_n^{\mathrm{semi}}$ of \lk{definition.17.3.19}{Definition\nobreakspace 17.3.19\null } extends uniquely up to contractible choice to an equivalence
\[
  \Xi_n\colon\NestR{n}\xrightarrow{\ \simeq\ }\Nest_n
  \qquad\text{in }\Fun(\Delta^{\op}\times\Delta^{\op},\Spa)
\]
whose restriction to nesting degree~$0$ is the Compact Moduli equivalence $\mol\colon\PastR{n}_\bullet\xrightarrow{\simeq}(\Mol_n)_\bullet$ (\lk{theorem.15.4.2}{Theorem\nobreakspace 15.4.2\null }).
\end{theorem}
\begin{proof}[prf:emod-nested-boxes]
Set $\mathcal C=\Fun(\Delta^{\op},\Spa)$.
Because $\Nest_n\in\Cat(\mathcal C)$ (\lk{proposition.7.1.31}{Proposition\nobreakspace 7.1.31\null } for $n\geq1$, \lk{definition.17.3.19}{Definition\nobreakspace 17.3.19\null } for $n=0$), its restriction $\Nest_n|_{\Delta^{\op}\times\Delta_{\inj}^{\op}}$ lies in $\Cat_{\mathrm{qu}}(\mathcal C)$ with quasi-unit $s_0$ (\lk{section*.3096}{Proposition\nobreakspace A.4.2\null \nobreakspace\textup{{\textup  {(i)}}\null }}).
Transporting quasi-unitality along the equivalence $\Xi_n^{\mathrm{semi}}\colon\NestR{n}|_{\Delta^{\op}\times\Delta_{\inj}^{\op}}\xrightarrow{\simeq}\Nest_n|_{\Delta^{\op}\times\Delta_{\inj}^{\op}}$ of \lk{definition.17.3.19}{Definition\nobreakspace 17.3.19\null } places $\NestR{n}|_{\Delta^{\op}\times\Delta_{\inj}^{\op}}$ in $\Cat_{\mathrm{qu}}(\mathcal C)$ and makes $\Xi_n^{\mathrm{semi}}$ an equivalence in $\Cat_{\mathrm{qu}}(\mathcal C)$ (\lk{section*.1638}{Lemma\nobreakspace 14.2.6\null \nobreakspace\textup{{\textup  {(ii)}}\null }}).
By \lk{section*.3096}{Proposition\nobreakspace A.4.2\null \nobreakspace\textup{{\textup  {(i)}}\null }}, $\NestR{n}|_{\Delta^{\op}\times\Delta_{\inj}^{\op}}$ and $\Xi_n^{\mathrm{semi}}$ extend uniquely up to contractible choice to an object $\NestR{n}\in\Cat(\mathcal C)\subseteq\Fun(\Delta^{\op}\times\Delta^{\op},\Spa)$ and an equivalence $\Xi_n\colon\NestR{n}\xrightarrow{\simeq}\Nest_n$.
Since $\Nest_n\in\mathsf{DblCat}^{\mathrm{OF}}_\infty$ (\lk{theorem.7.1.41}{Theorem\nobreakspace 7.1.41\null } for $n\geq1$, and by terminality for $n=0$) and $\mathsf{DblCat}^{\mathrm{OF}}_\infty$ is closed under equivalence, we have $\NestR{n}\in\mathsf{DblCat}^{\mathrm{OF}}_\infty$.
At $b=0$, $\Xi_n$ restricts to $\mol$ by \lk{proposition.17.3.18}{Proposition\nobreakspace 17.3.18\null } (and by terminality when $n=0$).
\end{proof}

\begin{definition}[The box staircase]
\label{def:emod-box-staircase}
Let $n\geq0$.
The \emph{box staircase} is the simplicial space obtained by applying \lk{construction.7.1.33}{Construction\nobreakspace 7.1.33\null } to $\NestR{n}\colon\Delta^{\op}\times\Delta^{\op}\to\Spa$ (\lk{theorem.17.3.20}{Theorem\nobreakspace 17.3.20\null }):
\[
  \Stair(\NestR{n})_k=\Map_{\Fun(\Delta^{\op}\times\Delta^{\op},\Spa)}\bigl(\mathrm{St}_k,\,\NestR{n}\bigr).
\]
A $1$-simplex of $\Stair(\NestR{n})$ is \emph{active} or \emph{inert} according as it lies in the essential image of $\NestR{n}[1,0]\to\Stair(\NestR{n})_1$ or of $\NestR{n}[0,1]\to\Stair(\NestR{n})_1$, respectively (\lk{proposition.A.2.2}{Proposition\nobreakspace A.2.2\null }).
\end{definition}

\begin{corollary}[Degree-zero and degree-one identifications of the box staircase]
\label{cor:emod-box-staircase-degree-zero}
For every $n\geq0$, there is an equivalence $\NestR{n}[\bullet,0]\simeq\PastR{n}_\bullet$ (represented for $n\geq1$ by outward continuation $\abs{\mathrm{ext}_0}\simeq\abs{\operatorname{int}}\circ\abs{j}^{-1}$, and by terminality for $n=0$); in particular, it identifies the object space $\Stair(\NestR{n})_0\simeq\NestR{n}[0,0]$ with $\PastR{n}_0$ and the active arrows $\NestR{n}[1,0]$ with $\PastR{n}_1$.
\end{corollary}
\begin{proof}[prf:emod-box-staircase-degree-zero]
By \lk{corollary.17.1.43}{Corollary\nobreakspace 17.1.43\null } and \lk{lemma.17.1.42}{Lemma\nobreakspace 17.1.42\null }, $\NestR{n}[\bullet,0]\simeq\PastR{n}_\bullet$ for every $n\geq0$, realized for $n\geq1$ by $\abs{\mathrm{ext}_0}\simeq\abs{\operatorname{int}}\circ\abs{j}^{-1}$ and for $n=0$ by terminality.
Because $\NestR{n}\in\mathsf{DblCat}^{\mathrm{OF}}_\infty$ (\lk{theorem.17.3.20}{Theorem\nobreakspace 17.3.20\null }), \lk{definition.17.3.21}{Definition\nobreakspace 17.3.21\null } and \lk{proposition.A.2.2}{Proposition\nobreakspace A.2.2\null } identify the object space $\Stair(\NestR{n})_0\simeq\NestR{n}[0,0]$ with $\PastR{n}_0$ and the active arrows $\NestR{n}[1,0]$ with $\PastR{n}_1$.
\end{proof}

\begin{corollary}[The box staircase is $\Mol_n^+$]
\label{cor:emod-box-staircase}
For every $n\geq0$, applying $\Stair$ to the equivalence $\Xi_n$ of \lk{theorem.17.3.20}{Theorem\nobreakspace 17.3.20\null } yields an equivalence of complete Segal spaces
\[
  \Stair(\Xi_n)\colon\Stair(\NestR{n})\xrightarrow{\ \simeq\ }\Stair(\Nest_n)\simeq\Mol_n^+
\]
carrying the active and inert morphisms of $\Stair(\NestR{n})$ (\lk{definition.17.3.21}{Definition\nobreakspace 17.3.21\null }) onto those of $\Mol_n^+$ (\lk{theorem.7.1.41}{Theorem\nobreakspace 7.1.41\null }, \lk{convention.7.1.47}{Convention\nobreakspace 7.1.47\null }).
In particular, the active and inert morphisms form an orthogonal factorization system on $\Stair(\NestR{n})$.
\end{corollary}
\begin{proof}[prf:emod-box-staircase]
By \lk{theorem.17.3.20}{Theorem\nobreakspace 17.3.20\null }, $\Xi_n\colon\NestR{n}\xrightarrow{\simeq}\Nest_n$ is an equivalence in $\mathsf{DblCat}^{\mathrm{OF}}_\infty$.
We have $\Stair(\Nest_n)\simeq\Mol_n^+$ by \lk{notation.7.1.39}{Notation\nobreakspace 7.1.39\null } for $n\geq1$, and by terminality and \lk{convention.7.1.47}{Convention\nobreakspace 7.1.47\null } for $n=0$.
Applying $\Stair$ (\lk{construction.7.1.33}{Construction\nobreakspace 7.1.33\null }, \lk{definition.17.3.21}{Definition\nobreakspace 17.3.21\null }, \lk{proposition.A.2.3}{Proposition\nobreakspace A.2.3\null }) therefore yields the equivalence of complete Segal spaces $\Stair(\Xi_n)\colon\Stair(\NestR{n})\xrightarrow{\simeq}\Mol_n^+$ matching active and inert morphisms and transporting the orthogonal factorization system (\lk{theorem.7.1.41}{Theorem\nobreakspace 7.1.41\null }, \lk{proposition.7.1.32}{Proposition\nobreakspace 7.1.32\null }).
\end{proof}

\begin{corollary}[Paths in $\PastR{n}_0$ give active and inert equivalences]
\label{cor:emod-paths-equivalences}
For every $n\geq0$, every path in $\PastR{n}_0$ from $Y'$ to $Y$ defines an equivalence $Y'\xrightarrow{\simeq}Y$ in $\Stair(\NestR{n})$ (\lk{corollary.17.3.22}{Corollary\nobreakspace 17.3.22\null }) that is both active and inert.
When $n=0$, we have $\Stair(\NestR{0})\simeq\{\bullet\}$ and every morphism is an equivalence.
\end{corollary}
\begin{proof}[prf:emod-paths-equivalences]
By \lk{corollary.17.3.23}{Corollary\nobreakspace 17.3.23\null }, $\Stair(\NestR{n})$ is a complete Segal space, so its degeneracy $s_0$ identifies $\Stair(\NestR{n})_0\simeq\PastR{n}_0$ with the space of equivalences.
Hence every path in $\PastR{n}_0$ from $Y'$ to $Y$ defines an equivalence $Y'\xrightarrow{\simeq}Y$.
The active and inert morphisms form an orthogonal factorization system on $\Stair(\NestR{n})$ (\lk{corollary.17.3.23}{Corollary\nobreakspace 17.3.23\null }), and every equivalence lies in both classes of such a system.
When $n=0$, $\Stair(\NestR{0})\simeq\Mol_0^+\simeq\{\bullet\}$ (\lk{corollary.17.3.23}{Corollary\nobreakspace 17.3.23\null }, \lk{convention.7.1.47}{Convention\nobreakspace 7.1.47\null }), so every morphism is an equivalence.
\end{proof}

Two lemmas compute the box staircase from fixed cubes: \lk{lemma.7.1.35}{Lemma\nobreakspace 7.1.35\null } presents the staircase $\mathrm{St}_k$ (\lk{construction.7.1.33}{Construction\nobreakspace 7.1.33\null }) as a left Kan extension of a semi-simplicial presheaf, and \lk{lemma.17.3.26}{Lemma\nobreakspace 17.3.26\null } uses this to compute $\Stair(\NestR{n})_k$ from fixed cubes.

\begin{construction}[Fixed-cube staircase pullbacks]
\label{con:emod-fixed-cube-pullback}
Let $n,k\geq0$, and use \lk{definition.17.1.20}{Definition\nobreakspace 17.1.20\null }.
The \emph{fixed-cube staircase pullback} $\mathrm{St}_k^{\mathrm{fix}}\in\sSet$ is the strict iterated pullback
\[
  \mathrm{St}_k^{\mathrm{fix}}
  =\sNest^{\mathrm{fix}}_{k,0}\mathop{\times}_{\sNest^{\mathrm{fix}}_{k-1,0}}\sNest^{\mathrm{fix}}_{k-1,1}\mathop{\times}_{\sNest^{\mathrm{fix}}_{k-2,1}}\cdots\mathop{\times}_{\sNest^{\mathrm{fix}}_{0,k-1}}\sNest^{\mathrm{fix}}_{0,k}.
\]
For $n=0$, this is $\Delta^0$.
For $n\geq1$, its $p$-simplices are the tuples $\mathbf A=(A^{(0)},\ldots,A^{(k)})$ with $A^{(m)}\in(\sNest^{\mathrm{fix}}_{k-m,m})_p$ on $D_{m+1}\times\DSt{k-m}\times\Delta^p$ satisfying $d_0A^{(m)}=d_{\mathrm{last}}A^{(m+1)}$ for every $0\leq m<k$.
\end{construction}

\begin{lemma}[Fixed-cube presentation of the box staircase]
\label{lem:emod-fixed-cube-staircase}
Let $n,k\geq0$, and use \lk{construction.7.1.34}{Construction\nobreakspace 7.1.34\null } and \lk{construction.17.3.25}{Construction\nobreakspace 17.3.25\null }.
Then $\mathrm{St}_k^{\mathrm{fix}}$ is a Kan complex, and the map
\[
  \abs{\mathrm{St}_k^{\mathrm{fix}}}
  \xrightarrow{\;\simeq\;}
  \Map_{\Fun(\Delta^{\op}\times\Delta_{\inj}^{\op},\Spa)}\bigl(\mathrm{St}_k^{\mathrm{semi}},\,\abs{\sNest}\bigr)
\]
induced by the inclusions $j\colon\sNest^{\mathrm{fix}}_{a,b}\to\sNest_{a,b}$ (\lk{proposition.17.1.27}{Proposition\nobreakspace 17.1.27\null }) and the zigzag presentation of \lk{lemma.7.1.35}{Lemma\nobreakspace 7.1.35\null }, together with the restriction map
\[
  \Stair(\NestR{n})_k
  \xrightarrow{\;\simeq\;}
  \Map_{\Fun(\Delta^{\op}\times\Delta_{\inj}^{\op},\Spa)}\bigl(\mathrm{St}_k^{\mathrm{semi}},\,\abs{\sNest}\bigr)
\]
along the equivalence $(j_1)_!\mathrm{St}_k^{\mathrm{semi}}\xrightarrow{\simeq}\mathrm{St}_k$ adjoint to the inclusion $\mathrm{St}_k^{\mathrm{semi}}\subseteq j_1^*\mathrm{St}_k$ (\lk{lemma.7.1.35}{Lemma\nobreakspace 7.1.35\null }), are equivalences.
\end{lemma}
\begin{proof}[prf:emod-fixed-cube-staircase]
By \lk{lemma.17.1.25}{Lemma\nobreakspace 17.1.25\null }, each $d_{\mathrm{last}}\colon\sNest^{\mathrm{fix}}_{k-m-1,m+1}\to\sNest^{\mathrm{fix}}_{k-m-1,m}$ is a Kan fibration between Kan complexes.
Hence $\mathrm{St}_k^{\mathrm{fix}}$ is a Kan complex computing the homotopy limit of the zigzag $\sNest^{\mathrm{fix}}_{k,0}\xrightarrow{d_0}\sNest^{\mathrm{fix}}_{k-1,0}\xleftarrow{d_{\mathrm{last}}}\cdots\xleftarrow{d_{\mathrm{last}}}\sNest^{\mathrm{fix}}_{0,k}$ (\lk{proposition.13.1.1}{Proposition\nobreakspace 13.1.1\null }).
Because $(j_1)_!\mathrm{St}_k^{\mathrm{semi}}\xrightarrow{\simeq}\mathrm{St}_k$ (\lk{lemma.7.1.35}{Lemma\nobreakspace 7.1.35\null }), the adjunction $(j_1)_!\dashv j_1^*$ yields the right equivalence, since $j_1^*\NestR{n}=\abs{\sNest}$.
The representable zigzag colimit presentation of $\mathrm{St}_k^{\mathrm{semi}}$ (\lk{lemma.7.1.35}{Lemma\nobreakspace 7.1.35\null }) together with the weak equivalences $j\colon\sNest^{\mathrm{fix}}_{a,b}\xrightarrow{\simeq}\sNest_{a,b}$ (\lk{proposition.17.1.27}{Proposition\nobreakspace 17.1.27\null }) yields the left equivalence.
\end{proof}

We now identify the nesting degeneracy $s_0$ of $\NestR{n}$ (\lk{theorem.17.3.20}{Theorem\nobreakspace 17.3.20\null }) with outer collar inflation by applying \lk{section*.1685}{Lemma\nobreakspace 14.4.7\null \nobreakspace\textup{{\textup  {(iii)}}\null }} to the strict right unit data of \lk{lemma.17.1.48}{Lemma\nobreakspace 17.1.48\null }.

\begin{proposition}[The nesting unit of $\NestR{n}$ is outer collar inflation]
\label{prop:emod-nested-unit}
For every $n\geq0$, set $\mathcal C=\Fun(\Delta^{\op},\Spa)$, and let $u_0\colon\sNest_{\bullet,0}\to\sNest_{\bullet,1}$ and $H_0\colon\sNest_{\bullet,0}\times\Delta^1\to\sNest_{\bullet,0}$ be the outer collar inflation and collar-shrinking homotopy of \lk{construction.17.1.44}{Construction\nobreakspace 17.1.44\null }.
Then the nesting degeneracy $s_0\colon\NestR{n}[\bullet,0]\to\NestR{n}[\bullet,1]$ of \lk{theorem.17.3.20}{Theorem\nobreakspace 17.3.20\null } is equivalent to $\abs{u_0}$ with endpoint equivalence $(\const,\abs{H_0})$ in the slice $\mathcal C_{/(\NestR{n}[\bullet,0]\times\NestR{n}[\bullet,0])}$.
In particular, $(\abs{u_0},(\const,\abs{H_0}))$ is a quasi-unit for $\NestR{n}|_{\Delta^{\op}\times\Delta_{\inj}^{\op}}$ (\lk{section*.1633}{Definition\nobreakspace 14.2.5\null \nobreakspace\textup{{\textup  {(1)}}\null }}).
\end{proposition}
\begin{proof}[prf:emod-nested-unit]
The restriction of $\NestR{n}$ to injective maps in the nesting variable is quasi-unital (\lk{theorem.17.3.20}{Theorem\nobreakspace 17.3.20\null }).
The endpoint diagram and right unit data of \lk{lemma.17.1.48}{Lemma\nobreakspace 17.1.48\null } give a quasi-unit with underlying map $\abs{u_0}$ (\lk{section*.1685}{Lemma\nobreakspace 14.4.7\null \nobreakspace\textup{{\textup  {(iii)}}\null }}).
Its endpoint paths are $(\const,\abs{H_0})$, since both become constant after applying the endpoint equivalence $\abs{\pi}$.
The unit degeneracy $s_0$ of the unital extension gives the same quasi-unit up to equivalence in the endpoint slice (\lk{section*.3096}{Proposition\nobreakspace A.4.2\null \nobreakspace\textup{{\textup  {(i)}}\null }}, \lk{lemma.14.2.6}{Lemma\nobreakspace 14.2.6\null }).
\end{proof}

\section{Box zooms}\label{sec:emod-box-zooms}

This section defines box zooms into collared boxes (\lk{definition.17.4.2}{Definition\nobreakspace 17.4.2\null }) and proves that they represent all inert morphisms of $\Stair(\NestR{n})$ up to equivalence (\lk{proposition.17.4.3}{Proposition\nobreakspace 17.4.3\null }), as used in the escape-moduli comparison (\lk{theorem.19.6.1}{Theorem\nobreakspace 19.6.1\null }) and \lk{chapter.20}{Chapter\nobreakspace 20\null }.

\begin{lemma}[Admissible radii give box-zoom vertices]
\label{lem:emod-box-zoom-vertex}
Let $n\geq1$, let $Y\in\Past(\FlagR{n})$ be a compact pasting diagram of end radius $R>0$ (\lk{definition.13.6.2}{Definition\nobreakspace 13.6.2\null }), regarded as a point of $\PastR{n}_0$, and let $B\subseteq\R^n$ be a box collared in $Y$ (\lk{definition.17.1.6}{Definition\nobreakspace 17.1.6\null }).
Set $I_{Y,B}=\{M>R:B\boxin D_M\}$ (\lk{notation.17.1.2}{Notation\nobreakspace 17.1.2\null }) and $Y_B=\operatorname{ext}(Y\|_B)\in\PastR{n}_0$ (\lk{section*.2064}{Lemma\nobreakspace 17.1.10\null \nobreakspace\textup{{\textup  {(i)}}\null }}, \lk{section*.2072}{Lemma\nobreakspace 17.1.14\null \nobreakspace\textup{{\textup  {(ii)}}\null }}), and let $\mathcal M_{Y,B}$ be the simplicial set of PL maps $\Delta^p\to I_{Y,B}$.
\begin{enumerate}[label=\textup{(\roman*)}]
  \item\ilb{item:emod-box-zoom-vertex-interval}
    The set $I_{Y,B}$ is a nonempty convex open interval, and for every $M\in I_{Y,B}$, the pair $((B\boxin D_M),Y\|_{D_M})$ is a vertex of $\sNest_{0,1}$ whose faces $d_1=(B,Y\|_B)$ and $d_0=(D_M,Y\|_{D_M})$ map under $\mathrm{ext}_0$ (\lk{corollary.17.1.43}{Corollary\nobreakspace 17.1.43\null }) to $Y_B$ and $Y$, respectively.
  \item\ilb{item:emod-box-zoom-vertex-independence}
    The simplicial set $\mathcal M_{Y,B}$ is a contractible Kan complex, and the assignment
    \[
      M\longmapsto\bigl((B\boxin D_{M(q)})_q,\,(Y\times\Delta^p)\|_{D_{M(\cdot)}}\bigr)
    \]
    defines a simplicial map $\mathcal M_{Y,B}\to\sNest_{0,1}$ whose inner face is constant at $(B,Y\|_B)$ and whose outer face maps under $\mathrm{ext}_0$ to the constant diagram at $Y$.
    In particular, the inert morphism of $\Stair(\NestR{n})$ represented by $((B\boxin D_M),Y\|_{D_M})$ is independent of $M\in I_{Y,B}$ up to the contractible space $\abs{\mathcal M_{Y,B}}$.
\end{enumerate}
\end{lemma}
\begin{proof}[prf:emod-box-zoom-vertex]
Since $B$ is compact, $I_{Y,B}$ is an open ray $(M_0,\infty)$ for $M_0=\max\{R,\,\max_{x\in B}\norm{x}_\infty\}$, hence is a nonempty convex open interval.
By \lk{lemma.12.1.6}{Lemma\nobreakspace 12.1.6\null }, $\mathcal M_{Y,B}$ is a contractible Kan complex.

Let $p\geq0$ and $M\in(\mathcal M_{Y,B})_p$.
Then $(B\boxin D_{M(q)})_q$ lies in $(\operatorname{BoxCh}_1)_p$.
By compactness of $\Delta^p$, $\eta_0=\min_{q\in\Delta^p}(M(q)-R)$ is strictly positive.
The box $B$ has a fixed collar in $Y$, while every $D_{M(q)}$ is collared in $Y$ with width $\eta_0$ (\lk{section*.2071}{Lemma\nobreakspace 17.1.14\null \nobreakspace\textup{{\textup  {(i)}}\null }}).
Hence both $B$ and $D_{M(\cdot)}$ are fibrewise collared in $Y\times\Delta^p$ with a common positive width (\lk{definition.17.1.17}{Definition\nobreakspace 17.1.17\null }).
By \lk{section*.2089}{Lemma\nobreakspace 17.1.29\null \nobreakspace\textup{{\textup  {(ii)}}\null }}, $((B\boxin D_{M(q)})_q,(Y\times\Delta^p)\|_{D_{M(\cdot)}})$ lies in $(\sNest_{0,1})_p$, and the assignment commutes strictly with external ordinal maps (\lk{section*.1381}{Lemma\nobreakspace 13.3.3\null \nobreakspace\textup{{\textup  {(i)}}\null }}).
Its inner face $d_1$ is the constant $p$-simplex $(B,(Y\|_B)\times\Delta^p)$ (\lk{section*.2096}{Lemma\nobreakspace 17.1.35\null \nobreakspace\textup{{\textup  {(i)}}\null }}), which maps under $\mathrm{ext}_0$ to the constant $p$-simplex at $Y_B$ (\lk{lemma.17.1.40}{Lemma\nobreakspace 17.1.40\null }).
Put $V=Y\times\Delta^p$ and choose $L$ with $R<L<\min_{q\in\Delta^p}M(q)$.
Then $(D_L,V\|_{D_L})$ is a $p$-simplex of $\sNest_{0,0}$ with $\operatorname{ext}(V\|_{D_L})=V$ (\lk{section*.2071}{Lemma\nobreakspace 17.1.14\null \nobreakspace\textup{{\textup  {(i)}}\null }}, \lk{section*.2089}{Lemma\nobreakspace 17.1.29\null \nobreakspace\textup{{\textup  {(ii)}}\null }}).
Since $D_L\subseteq D_{M(q)}$ for every $q\in\Delta^p$, \lk{section*.2104}{Lemma\nobreakspace 17.1.39\null \nobreakspace\textup{{\textup  {(ii)}}\null }} gives $\operatorname{ext}(V\|_{D_{M(\cdot)}})=V$, so the outer face $d_0$ maps under $\mathrm{ext}_0$ to the constant $p$-simplex at $Y$.
Specializing to $p=0$ gives~\lk{section*.2205}{\textup{{\textup  {(i)}}\null }}, and passing to realizations via \lk{corollary.17.3.22}{Corollary\nobreakspace 17.3.22\null } gives~\lk{section*.2206}{\textup{{\textup  {(ii)}}\null }}.
\end{proof}

\begin{definition}[Box zooms]
\label{def:emod-box-zoom}
Let $n\geq1$, let $Y\in\Past(\FlagR{n})$ be a compact pasting diagram of end radius $R>0$ (\lk{definition.13.6.2}{Definition\nobreakspace 13.6.2\null }), regarded as a point of $\PastR{n}_0$, let $B\subseteq\R^n$ be a box collared in $Y$ (\lk{definition.17.1.6}{Definition\nobreakspace 17.1.6\null }), and let $M\in I_{Y,B}$ (\lk{lemma.17.4.1}{Lemma\nobreakspace 17.4.1\null }).
Put $Y_B=\operatorname{ext}(Y\|_B)\in\PastR{n}_0$.
The \emph{box zoom} of $Y$ into $B$ is the inert morphism
\[
  \BZoom_{Y,B}\colon Y_B\inertto Y
  \qquad\text{in }\Stair(\NestR{n})
\]
(\lk{definition.17.3.21}{Definition\nobreakspace 17.3.21\null }, \lk{corollary.17.3.22}{Corollary\nobreakspace 17.3.22\null }) represented by $((B\boxin D_M),Y\|_{D_M})\in(\sNest_{0,1})_0$; it is inert by \lk{definition.17.3.21}{Definition\nobreakspace 17.3.21\null } and independent of $M\in I_{Y,B}$ up to contractible choice by \lk{section*.2206}{Lemma\nobreakspace 17.4.1\null \nobreakspace\textup{{\textup  {(ii)}}\null }}.
\end{definition}

\begin{proposition}[Every inert morphism is a box zoom]
\label{prop:emod-zooms-inert}
Let $n\geq1$ and $Y\in\PastR{n}_0$.
\begin{enumerate}[label=\textup{(\roman*)}]
  \item\ilb{item:emod-zooms-inert-maps-represented-box}
    Every inert morphism $X\inertto Y$ of $\Stair(\NestR{n})$ (\lk{definition.17.3.21}{Definition\nobreakspace 17.3.21\null }) is equivalent in $\Stair(\NestR{n})_{/Y}$ to a composite
    \[
      Y'_B\xinertto[\;\BZoom_{Y',B}\;]Y'\xrightarrow{\;\simeq\;}Y
    \]
    (\lk{definition.17.4.2}{Definition\nobreakspace 17.4.2\null }) for some equivalence $Y'\xrightarrow{\simeq}Y$ and some box $B$ collared in $Y'$.
  \item\ilb{item:emod-zooms-inert-composition-nested-box}
    If $Y\in\Past(\FlagR{n})$ is a compact pasting diagram and $B\boxin B'$ are boxes collared in $Y$, then $B$ is collared in $Y_{B'}$ and
    \[
      \BZoom_{Y,B'}\circ\BZoom_{Y_{B'},B}\;\simeq\;\BZoom_{Y,B}
      \qquad\text{in }\Stair(\NestR{n}).
    \]
\end{enumerate}
\end{proposition}
\begin{proof}[prf:emod-zooms-inert]
\emph{Assertion~\lk{section*.2208}{\textup{{\textup  {(i)}}\null }}.}
Every inert morphism $X\inertto Y$ in $\Stair(\NestR{n})$ lies in the essential image of $\NestR{n}[0,1]=\abs{\sNest_{0,1}}$, hence is represented by a vertex $((B_0\boxin B_1),E)\in(\sNest_{0,1})_0$ together with a path in $\PastR{n}_0$ from $Y'=\operatorname{ext}(E)$ to $Y$ (\lk{corollary.17.3.22}{Corollary\nobreakspace 17.3.22\null }, \lk{section*.2072}{Lemma\nobreakspace 17.1.14\null \nobreakspace\textup{{\textup  {(ii)}}\null }}).
Here $E=Y'\|_{B_1}$ (\lk{construction.17.1.32}{Construction\nobreakspace 17.1.32\null }), and $B_0$ and $B_1$ are collared in $Y'$ (\lk{section*.2093}{Lemma\nobreakspace 17.1.33\null \nobreakspace\textup{{\textup  {(ii)}}\null }}).
Choose $M\in I_{Y',B_1}$ (\lk{lemma.17.4.1}{Lemma\nobreakspace 17.4.1\null }).
By \lk{lemma.17.1.49}{Lemma\nobreakspace 17.1.49\null } with $B''=D_M$, a $1$-simplex $\sigma$ of $\sNest_{0,1}$ joins $((B_0\boxin B_1),E)$ to $((B_0\boxin D_M),Y'\|_{D_M})$, which represents $\BZoom_{Y',B_0}$ (\lk{definition.17.4.2}{Definition\nobreakspace 17.4.2\null }).
Its face $d_1\sigma$ is degenerate, and its face $d_0\sigma$ is the path $s\mapsto(B_1^{(s)},Y'\|_{B_1^{(s)}})$ in $\sNest_{0,0}$, on which $\mathrm{ext}_0$ is constant at $Y'$ (\lk{section*.2104}{Lemma\nobreakspace 17.1.39\null \nobreakspace\textup{{\textup  {(ii)}}\null }}).
Composing with $Y'\xrightarrow{\simeq}Y$ gives the asserted equivalence in $\Stair(\NestR{n})_{/Y}$.

\emph{Assertion~\lk{section*.2209}{\textup{{\textup  {(ii)}}\null }}.}
Choose $M\in I_{Y,B'}$ (\lk{lemma.17.4.1}{Lemma\nobreakspace 17.4.1\null }).
Since $B$, $B'$, and $D_M$ are collared in $Y$ (\lk{section*.2071}{Lemma\nobreakspace 17.1.14\null \nobreakspace\textup{{\textup  {(i)}}\null }}), the vertex $\tau=((B\boxin B'\boxin D_M),Y\|_{D_M})$ lies in $(\sNest_{0,2})_0$ (\lk{section*.2089}{Lemma\nobreakspace 17.1.29\null \nobreakspace\textup{{\textup  {(ii)}}\null }}) and defines a point of $\NestR{n}[0,2]$.
Its faces $d_0\tau=((B'\boxin D_M),Y\|_{D_M})$ and $d_1\tau=((B\boxin D_M),Y\|_{D_M})$ represent $\BZoom_{Y,B'}$ and $\BZoom_{Y,B}$ (\lk{definition.17.4.2}{Definition\nobreakspace 17.4.2\null }).
Its face $d_2\tau=((B\boxin B'),Y\|_{B'})$ lies in $(\sNest_{0,1})_0$, and $Y_{B'}=\operatorname{ext}(Y\|_{B'})$ agrees with $Y$ on $\operatorname{int}(B')$ (\lk{section*.2068}{Lemma\nobreakspace 17.1.13\null \nobreakspace\textup{{\textup  {(i)}}\null }}).
Choose $\eta>0$ such that $B$ is collared in $Y$ with width $\eta$ and $B^{+\eta}\subseteq\operatorname{int}(B')$.
Every face collar $W_{J,\eta}^\epsilon(B)$ lies in $\operatorname{int}(B')$, so $B$ is collared in $Y_{B'}$ with width $\eta$ (\lk{section*.2058}{Lemma\nobreakspace 17.1.7\null \nobreakspace\textup{{\textup  {(ii)}}\null }}), and $(Y_{B'})_B=\operatorname{ext}(Y\|_B)=Y_B$.
Choose $M'\in I_{Y_{B'},B'}$ (\lk{lemma.17.4.1}{Lemma\nobreakspace 17.4.1\null }).
By \lk{lemma.17.1.49}{Lemma\nobreakspace 17.1.49\null } applied to $d_2\tau$ with $B''=D_{M'}$, a $1$-simplex of $\sNest_{0,1}$ with degenerate face $d_1$ joins $d_2\tau$ to $((B\boxin D_{M'}),Y_{B'}\|_{D_{M'}})$, which represents $\BZoom_{Y_{B'},B}$.
Its face $d_0$ is a path in $\sNest_{0,0}$ from $(B',Y\|_{B'})$ to $(D_{M'},Y_{B'}\|_{D_{M'}})$, along which the composite with $\BZoom_{Y,B'}$ is formed.
Hence $\tau$ witnesses $\BZoom_{Y,B'}\circ\BZoom_{Y_{B'},B}\simeq\BZoom_{Y,B}$ (\lk{proposition.17.1.47}{Proposition\nobreakspace 17.1.47\null }, \lk{definition.17.3.21}{Definition\nobreakspace 17.3.21\null }).
\end{proof}

\begin{corollary}[Coordinatewise PL homeomorphisms act by inert equivalences]
\label{cor:emod-pl-homeo-inert}
Let $n\geq1$, let $\varphi=\varphi_1\times\cdots\times\varphi_n$ be a coordinatewise increasing PL homeomorphism of $\R^n$, and let $\varphi^*\colon\PastR{n}_0\to\PastR{n}_0$ be the map given in external degree $p$ by pullback along $\varphi\times\id_{\Delta^p}$.
For every $Y\in\PastR{n}_0$, chart transport in $\Chart_0^{\mathrm{box}}$ (\lk{construction.17.1.15}{Construction\nobreakspace 17.1.15\null }) defines a path in $\PastR{n}_0$ from $\varphi^*Y$ to $Y$, hence an inert equivalence $\varphi^*Y\xrightarrow{\simeq}Y$ in $\Stair(\NestR{n})$.
\end{corollary}
\begin{proof}[prf:emod-pl-homeo-inert]
Represent $Y$ by a family $E\in\Past(\FlagR{n}\times\Delta^p)$ and a point $t\in\Delta^p$ (\lk{definition.13.9.5}{Definition\nobreakspace 13.9.5\null }).
Choose $M>0$ larger than an end radius of $E$, let $F\in(\sNest^{\mathrm{fix}}_{0,0})_p$ be $E\|_{D_M}$ rescaled to $D_1$, and define $\phi_0,\phi_1\in(\Chart_0^{\mathrm{box}})_0$ by $\phi_0(y)=\varphi^{-1}(My)$ and $\phi_1(y)=My$.
Choose a $1$-simplex $\Phi\in(\Chart_0^{\mathrm{box}})_1$ from $\phi_0$ to $\phi_1$ (\lk{lemma.17.1.26}{Lemma\nobreakspace 17.1.26\null }).
Pushing families forward along charts gives a map
\[
  \sNest^{\mathrm{fix}}_{0,0}\times\Chart_0^{\mathrm{box}}\cong\sNest_{0,0}\mathop{\times}_{\operatorname{BoxCh}_0}\Chart_0^{\mathrm{box}}\longrightarrow\sNest_{0,0},
\]
where the isomorphism is that of the proof of \lk{proposition.17.1.27}{Proposition\nobreakspace 17.1.27\null } (\lk{lemma.17.1.22}{Lemma\nobreakspace 17.1.22\null }).
Its composite with $(F\circ\pr_1,\Phi\circ\pr_2)\colon\Delta^p\times\Delta^1\to\sNest^{\mathrm{fix}}_{0,0}\times\Chart_0^{\mathrm{box}}$ restricts over the two vertices of $\Delta^1$ to the $p$-simplices
\[
  \bigl(\varphi^{-1}(D_M),\,((\varphi\times\id_{\Delta^p})^*E)\|_{\varphi^{-1}(D_M)}\bigr)
  \qquad\text{and}\qquad
  \bigl(D_M,\,E\|_{D_M}\bigr).
\]
By \lk{section*.2071}{Lemma\nobreakspace 17.1.14\null \nobreakspace\textup{{\textup  {(i)}}\null }} and \lk{section*.2069}{Lemma\nobreakspace 17.1.13\null \nobreakspace\textup{{\textup  {(ii)}}\null }}, $\mathrm{ext}_0$ maps them to $(\varphi\times\id_{\Delta^p})^*E$ and $E$.
So $\abs{\mathrm{ext}_0}\colon\abs{\sNest_{0,0}}\xrightarrow{\simeq}\PastR{n}_0$ (\lk{corollary.17.1.43}{Corollary\nobreakspace 17.1.43\null }), restricted to $\{t\}\times[0,1]$, yields a path in $\PastR{n}_0$ from $\varphi^*Y$ to $Y$.
By \lk{corollary.17.3.24}{Corollary\nobreakspace 17.3.24\null }, this path defines an inert equivalence $\varphi^*Y\xrightarrow{\simeq}Y$ in $\Stair(\NestR{n})$.
\end{proof}

\section{Active nested boxes}\label{sec:emod-active-nested-boxes}

This section shows that the realization of active nested boxes is constant in the nesting degree and quasi-unital (\lk{theorem.17.5.6}{Theorem\nobreakspace 17.5.6\null }), supplying the active-compatibility input to the escape-moduli comparison (\lk{theorem.19.6.1}{Theorem\nobreakspace 19.6.1\null }).

\begin{lemma}[Active nested boxes as continuations of their inner family]
\label{lem:emod-active-continuation}
Let $n\geq1$, $a,b,p\geq0$, and $(\mathbf B,E)\in(\sNest_{a,b})_p$ with $\mathbf B=(B_0\boxin\cdots\boxin B_b)$, and put $F_0=E\|_{B_0}$ (\lk{notation.17.1.16}{Notation\nobreakspace 17.1.16\null }).
Then $(\mathbf B,E)\in(\sNest^{\mathrm{act}}_{a,b})_p$ (\lk{definition.17.1.46}{Definition\nobreakspace 17.1.46\null }) if and only if $\operatorname{ext}(E)=\operatorname{ext}(F_0)$ (\lk{construction.17.1.32}{Construction\nobreakspace 17.1.32\null }).
\end{lemma}
\begin{proof}[prf:emod-active-continuation]
The pair $(B_b,E)$ lies in $(\sNest_{a,0})_p$ as the image of $(\mathbf B,E)$ under $[0]\to[b]$, $0\mapsto b$ (\lk{lemma.17.1.30}{Lemma\nobreakspace 17.1.30\null }), so $\operatorname{ext}(E)$ is defined.
If $\operatorname{ext}(E)=\operatorname{ext}(F_0)$, then taking the face-refined restriction to $\angles{B_b}$ yields $E=\operatorname{ext}(F_0)\|_{B_b}$ (\lk{construction.17.1.32}{Construction\nobreakspace 17.1.32\null }), so $(\mathbf B,E)\in(\sNest^{\mathrm{act}}_{a,b})_p$ (\lk{definition.17.1.46}{Definition\nobreakspace 17.1.46\null }).
Conversely, if $(\mathbf B,E)\in(\sNest^{\mathrm{act}}_{a,b})_p$, then $E=\operatorname{ext}(F_0)\|_{B_b}$; since $(B_0,F_0)\in(\sNest_{a,0})_p$ and $B_0(q)\subseteq B_b(q)$ for every $q\in\Delta^p$, \lk{section*.2104}{Lemma\nobreakspace 17.1.39\null \nobreakspace\textup{{\textup  {(ii)}}\null }} gives $\operatorname{ext}(E)=\operatorname{ext}(F_0)$.
\end{proof}

\begin{lemma}[Active nested boxes form a subfunctor]
\label{lem:emod-active-subfunctor}
Let $n\geq0$.
The sets $(\sNest^{\mathrm{act}}_{a,b})_p$ of \lk{definition.17.1.46}{Definition\nobreakspace 17.1.46\null } form a subfunctor $\sNest^{\mathrm{act}}\subseteq\sNest\colon\Delta^{\op}\times\Delta_{\inj}^{\op}\to\sSet$.
For $n\geq1$, every $(\mathbf B,E)\in(\sNest^{\mathrm{act}}_{a,b})_p$, and every injective $\theta\colon[b']\to[b]$, writing $\theta^*(\mathbf B,E)=(\theta^*\mathbf B,E_\theta)$, one has $\operatorname{ext}(E_\theta)=\operatorname{ext}(E)$ (\lk{construction.17.1.32}{Construction\nobreakspace 17.1.32\null }).
\end{lemma}
\begin{proof}[prf:emod-active-subfunctor]
For $n=0$, we have $\sNest^{\mathrm{act}}=\sNest$ (\lk{definition.17.1.46}{Definition\nobreakspace 17.1.46\null }).
Assume $n\geq1$, and let $x=(\mathbf B,E)\in(\sNest^{\mathrm{act}}_{a,b})_p$ with inner face $(B_0,F_0)$.
By \lk{lemma.17.5.1}{Lemma\nobreakspace 17.5.1\null }, $\operatorname{ext}(E)=\operatorname{ext}(F_0)$.

\emph{Step~1: $\theta^*x\in(\sNest^{\mathrm{act}}_{a,b'})_p$ and $\operatorname{ext}(E_\theta)=\operatorname{ext}(E)$.}
Let $\theta\colon[b']\to[b]$ be injective in $\Delta_{\inj}$.
Then $\theta^*x=((B_{\theta(0)}\boxin\cdots\boxin B_{\theta(b')}),E_\theta)$ with $E_\theta=E\|_{B_{\theta(b')}}$ and inner family $F'_0=E\|_{B_{\theta(0)}}$ (\lk{lemma.17.1.30}{Lemma\nobreakspace 17.1.30\null }).
Since $x$ is active, $E=\operatorname{ext}(F_0)\|_{B_b}$ and $\operatorname{ext}(E)=\operatorname{ext}(F_0)$.
By \lk{section*.2096}{Lemma\nobreakspace 17.1.35\null \nobreakspace\textup{{\textup  {(i)}}\null }}, we have $E_\theta=\operatorname{ext}(F_0)\|_{B_{\theta(b')}}$ and $F'_0=\operatorname{ext}(F_0)\|_{B_{\theta(0)}}$.
Since both boxes contain $B_0$ fibrewise, \lk{section*.2104}{Lemma\nobreakspace 17.1.39\null \nobreakspace\textup{{\textup  {(ii)}}\null }} applied to $(B_0,F_0)$ yields $\operatorname{ext}(E_\theta)=\operatorname{ext}(F_0)=\operatorname{ext}(F'_0)$.
The continuation of the chain $\theta^*x$ and that of its outer face $(B_{\theta(b')},E_\theta)$ are both clamp-invariant beyond $B_{\theta(b')}$, both collar it (\lk{lemma.17.1.33}{Lemma\nobreakspace 17.1.33\null }, \lk{section*.2099}{Lemma\nobreakspace 17.1.37\null \nobreakspace\textup{{\textup  {(i)}}\null }}) and both restrict to $E_\theta$, so they agree (\lk{lemma.17.1.38}{Lemma\nobreakspace 17.1.38\null }).
Hence $\theta^*x\in(\sNest^{\mathrm{act}}_{a,b'})_p$ (\lk{lemma.17.5.1}{Lemma\nobreakspace 17.5.1\null }) and $\operatorname{ext}(E_\theta)=\operatorname{ext}(E)$.

\emph{Step~2: $g^*x\in(\sNest^{\mathrm{act}}_{a',b})_{p'}$.}
Let $g=\abs{\alpha}\times\abs{\sigma}$ be as in \lk{lemma.17.1.40}{Lemma\nobreakspace 17.1.40\null }.
Because the operators of $\sNest$ commute, the inner vertex of $g^*x$ is $g^*(B_0,F_0)$.
Applying \lk{lemma.17.1.40}{Lemma\nobreakspace 17.1.40\null } to $x$ and to $(B_0,F_0)$ yields
\[
  \operatorname{ext}(g^*E)=g^*\operatorname{ext}(E)=g^*\operatorname{ext}(F_0)=\operatorname{ext}(g^*F_0).
\]
Hence $g^*x\in(\sNest^{\mathrm{act}}_{a',b})_{p'}$ (\lk{lemma.17.5.1}{Lemma\nobreakspace 17.5.1\null }).
\end{proof}

\begin{proposition}[Outer collar inflation preserves active nested boxes]
\label{prop:emod-active-preservation}
Let $n\geq0$, and let $u_0,u_1,H_0,H_1$ be as in \lk{construction.17.1.44}{Construction\nobreakspace 17.1.44\null } and \lk{lemma.17.1.48}{Lemma\nobreakspace 17.1.48\null }.
Then
\begin{equations*}[rL1rL]
  u_0(\sNest^{\mathrm{act}}_{\bullet,0}) &\subseteq \sNest^{\mathrm{act}}_{\bullet,1}, &
  u_1(\sNest^{\mathrm{act}}_{\bullet,1}) &\subseteq \sNest^{\mathrm{act}}_{\bullet,2},\\
  H_0(\sNest^{\mathrm{act}}_{\bullet,0}\times\Delta^1) &\subseteq \sNest^{\mathrm{act}}_{\bullet,0}, &
  H_1(\sNest^{\mathrm{act}}_{\bullet,1}\times\Delta^1) &\subseteq \sNest^{\mathrm{act}}_{\bullet,1}.
\end{equations*}
\end{proposition}
\begin{proof}[prf:emod-active-preservation]
For $n=0$, we have $\sNest^{\mathrm{act}}=\sNest$ (\lk{definition.17.1.46}{Definition\nobreakspace 17.1.46\null }).
Assume $n\geq1$.
Because $\sNest^{\mathrm{act}}_{\bullet,0}=\sNest_{\bullet,0}$, the homotopy $H_0$ preserves $\sNest^{\mathrm{act}}$.

Let $y$ be an output of $u_0$, $u_1$, or $H_1$ on an active $p$-simplex $x$ with outer family $E$ and inner face $(B_0,F_0)$, where $F_0=E$ in the case of $u_0$.
By \lk{construction.17.1.44}{Construction\nobreakspace 17.1.44\null }, the family of $y$ is the face-refined restriction of $\operatorname{ext}(E)$ to the outer box of $y$.
The inner face of $y$ is $(B_0,F_0)$.
For $u_0$, this is $d_1u_0=\id$ (\lk{lemma.17.1.45}{Lemma\nobreakspace 17.1.45\null }).
For $u_1$, the identity $d_2u_1=\id$ (\lk{lemma.17.1.45}{Lemma\nobreakspace 17.1.45\null }) shows that $y$ restricts to $x$ on its first two boxes, so its inner face is that of $x$ (\lk{lemma.17.1.30}{Lemma\nobreakspace 17.1.30\null }).
For $H_1$, this is $d_1H_1=\const_{d_1}$, as computed in the proof of \lk{lemma.17.1.48}{Lemma\nobreakspace 17.1.48\null }.
By \lk{lemma.17.5.1}{Lemma\nobreakspace 17.5.1\null }, $\operatorname{ext}(E)=\operatorname{ext}(F_0)$.
Therefore the family of $y$ is the face-refined restriction of $\operatorname{ext}(F_0)$ to the outer box of $y$, with inner face $(B_0,F_0)$, so $y$ is active (\lk{definition.17.1.46}{Definition\nobreakspace 17.1.46\null }).
\end{proof}

\begin{notation}[Active realization and the shift functor]
\label{not:emod-active-realization}
For $n\geq0$, set $\mathcal C=\Fun(\Delta^{\op},\Spa)$, and let $A\in\Fun(\Delta_{\inj}^{\op},\mathcal C)$ be the realization $A_b=\abs{\sNest^{\mathrm{act}}_{\bullet,b}}$ (\lk{lemma.17.5.2}{Lemma\nobreakspace 17.5.2\null }).
For $0\leq j\leq b$, write $e_j\colon[0]\to[b]$ for the vertex inclusion $0\mapsto j$.
Let $T\colon\Delta_{\inj}\to\Delta_{\inj}$ be the shift functor sending $[m]\mapsto[m+1]$ and sending $\theta\colon[m']\to[m]$ to $(T\theta)(r)=\theta(r)$ ($0\leq r\leq m'$), $(T\theta)(m'+1)=m+1$.
Write $\iota\colon\id\Rightarrow T$ for the prefix inclusions $\iota_m\colon[m]\to[m+1]$ ($r\mapsto r$) and $\lambda\colon\const([0])\Rightarrow T$ for the last-vertex inclusions $\lambda_m\colon[0]\to[m+1]$ ($0\mapsto m+1$).
\end{notation}

\begin{lemma}[Active nested boxes are constant in the nesting degree]
\label{lem:emod-active-constancy}
Let $n\geq0$, and use \lk{notation.17.5.4}{Notation\nobreakspace 17.5.4\null }.
\begin{enumerate}[label=\textup{(\roman*)}]
  \item\ilb{item:emod-active-constancy-pullback}
    For $n\geq1$ and $a,b\geq0$, the inner-box map $\pi_b\colon\operatorname{BoxCh}_b\to\operatorname{BoxCh}_0$, $\mathbf B\mapsto B_0$, is a trivial Kan fibration, and $(\mathbf B,E)\mapsto(\mathbf B,(B_0,E\|_{B_0}))$ is an isomorphism of simplicial sets
    \[
      \sNest^{\mathrm{act}}_{a,b}\xrightarrow{\;\cong\;}\operatorname{BoxCh}_b\mathop{\times}_{\operatorname{BoxCh}_0}\sNest_{a,0}.
    \]
    Hence the inner-vertex restriction $e_0^*\colon\sNest^{\mathrm{act}}_{a,b}\to\sNest_{a,0}$ is a trivial Kan fibration.
  \item\ilb{item:emod-active-constancy-operators}
    For every injective $\theta\colon[b']\to[b]$, the map $\theta^*\colon A_b\to A_{b'}$ is an equivalence in $\mathcal C$.
  \item\ilb{item:emod-active-constancy-constant}
    The natural transformations $A(\iota)\colon A\circ T^{\op}\Rightarrow A$ and $A(\lambda)\colon A\circ T^{\op}\Rightarrow\const_{\Delta_{\inj}^{\op}}(A_0)$ are equivalences in $\Fun(\Delta_{\inj}^{\op},\mathcal C)$, yielding $A\simeq\const_{\Delta_{\inj}^{\op}}(A_0)$ with $A_0=\NestR{n}[\bullet,0]$ and degree-$0$ component homotopic to $\id_{A_0}$.
\end{enumerate}
\end{lemma}
\begin{proof}[prf:emod-active-constancy]
For $n=0$, we have $\sNest^{\mathrm{act}}=\Delta^0$ (\lk{definition.17.1.46}{Definition\nobreakspace 17.1.46\null }) and all three assertions hold.
Assume $n\geq1$.

\emph{Assertion~\lk{section*.2215}{\textup{{\textup  {(i)}}\null }}.}
A $p$-simplex of $\operatorname{BoxCh}_b$ consists of PL endpoint functions $\ell_{i,b}^-<\cdots<\ell_{i,0}^-<\ell_{i,0}^+<\cdots<\ell_{i,b}^+$ on $\Delta^p$ ($1\leq i\leq n$, \lk{section*.2074}{Construction\nobreakspace 17.1.15\null \nobreakspace\textup{{\textup  {(1)}}\null }}).
For $b=0$, $\pi_0=\id$; assume $b\geq1$.
Recording the inner box $B_0$ together with the $2nb$ positive PL gap functions $g_{i,r}^+=\ell_{i,r}^+-\ell_{i,r-1}^+$ and $g_{i,r}^-=\ell_{i,r-1}^--\ell_{i,r}^-$ ($1\leq i\leq n$, $1\leq r\leq b$), with inverse
\[
  \ell_{i,r}^+=\ell_{i,0}^++\sum_{s=1}^r g_{i,s}^+,
  \qquad
  \ell_{i,r}^-=\ell_{i,0}^--\sum_{s=1}^r g_{i,s}^-,
\]
identifies $\operatorname{BoxCh}_b\cong\operatorname{BoxCh}_0\times\mathcal P((0,\infty)^{2nb})$ over $\operatorname{BoxCh}_0$.
By \lk{lemma.12.1.6}{Lemma\nobreakspace 12.1.6\null }, $\mathcal P((0,\infty)^{2nb})$ is a contractible Kan complex, so $\pi_b$ is a trivial Kan fibration (\lk{proposition.A.9.10}{Proposition\nobreakspace A.9.10\null }).

The map $\Phi(\mathbf B,E)=(\mathbf B,(B_0,E\|_{B_0}))$ is simplicial, being built from the box projection and $e_0^*$.
Conversely, define $\Psi(\mathbf B,(B_0,F))=(\mathbf B,\operatorname{ext}(F)\|_{B_b})$.
By \lk{corollary.17.1.34}{Corollary\nobreakspace 17.1.34\null } applied to $(B_0,F)$ and $\mathbf B$, we have $(\mathbf B,\operatorname{ext}(F)\|_{B_b})\in(\sNest_{a,b})_p$.
By \lk{section*.2096}{Lemma\nobreakspace 17.1.35\null \nobreakspace\textup{{\textup  {(i)}}\null }} and \lk{construction.17.1.32}{Construction\nobreakspace 17.1.32\null }, its inner family is $(\operatorname{ext}(F)\|_{B_b})\|_{B_0}=\operatorname{ext}(F)\|_{B_0}=F$.
Hence $(\mathbf B,\operatorname{ext}(F)\|_{B_b})\in(\sNest^{\mathrm{act}}_{a,b})_p$ (\lk{definition.17.1.46}{Definition\nobreakspace 17.1.46\null }) and $\Phi\Psi=\id$.
For every $(\mathbf B,E)\in(\sNest^{\mathrm{act}}_{a,b})_p$, \lk{definition.17.1.46}{Definition\nobreakspace 17.1.46\null } gives $E=\operatorname{ext}(E\|_{B_0})\|_{B_b}$, so $\Psi\Phi=\id$.
Thus $\Phi$ is an isomorphism of simplicial sets.
Because trivial Kan fibrations are stable under pullback (\lk{proposition.A.9.10}{Proposition\nobreakspace A.9.10\null }), $e_0^*=\pr_2\circ\Phi$ is a trivial Kan fibration.

\emph{Assertion~\lk{section*.2216}{\textup{{\textup  {(ii)}}\null }}.}
For $b\geq0$, put $\varepsilon_b=\mathrm{ext}_0\circ e_0^*\colon\sNest^{\mathrm{act}}_{\bullet,b}\to\Past(\FlagR{n}\times\DSt{\bullet}\times\Delta^\bullet)$, with $\mathrm{ext}_0$ the outward continuation map of \lk{lemma.17.1.42}{Lemma\nobreakspace 17.1.42\null }.
By Assertion~\lk{section*.2215}{\textup{{\textup  {(i)}}\null }} and \lk{lemma.17.1.42}{Lemma\nobreakspace 17.1.42\null }, every $\varepsilon_b$ is an objectwise weak equivalence in $\Fun(\Delta^{\op},\sSet)$.
Let $\theta\colon[b']\to[b]$ be injective.
For every active simplex $(\mathbf B,E)$, both $(\mathbf B,E)$ and $\theta^*(\mathbf B,E)=(\theta^*\mathbf B,E_\theta)$ are active, and $\operatorname{ext}(E_\theta)=\operatorname{ext}(E)$ (\lk{lemma.17.5.2}{Lemma\nobreakspace 17.5.2\null }).
By \lk{lemma.17.5.1}{Lemma\nobreakspace 17.5.1\null }, the outward continuation of an active simplex is that of its inner family, so $\varepsilon_b(\mathbf B,E)=\operatorname{ext}(E)$.
Hence $\varepsilon_{b'}\circ\theta^*=\varepsilon_b$, and two-out-of-three shows that $\theta^*\colon\sNest^{\mathrm{act}}_{a,b}\to\sNest^{\mathrm{act}}_{a,b'}$ is a weak equivalence for every $a\geq0$.
Realization sends weak equivalences to equivalences in $\Spa$, so $\theta^*\colon A_b\to A_{b'}$ is an objectwise equivalence in $\mathcal C$, hence an equivalence (\lk{proposition.A.1.6}{Proposition\nobreakspace A.1.6\null }).

\emph{Assertion~\lk{section*.2217}{\textup{{\textup  {(iii)}}\null }}.}
The components $A(\iota_m)\colon A_{m+1}\to A_m$ and $A(\lambda_m)\colon A_{m+1}\to A_0$ are equivalences by Assertion~\lk{section*.2216}{\textup{{\textup  {(ii)}}\null }}.
Thus $A(\iota)$ and $A(\lambda)$ are equivalences in $\Fun(\Delta_{\inj}^{\op},\mathcal C)$ (\lk{proposition.A.1.6}{Proposition\nobreakspace A.1.6\null }), yielding $A\simeq A\circ T^{\op}\simeq\const_{\Delta_{\inj}^{\op}}(A_0)$.
In degree~$0$, we have $\iota_0=e_0$ and $\lambda_0=e_1$, so the degree-$0$ component is $d_0\circ d_1^{-1}$.
Since $\varepsilon_0\circ d_0=\varepsilon_1=\varepsilon_0\circ d_1$ and $\abs{\varepsilon_0}$ is an equivalence, $d_0\simeq d_1$, so $d_0\circ d_1^{-1}\simeq\id_{A_0}$.
Finally, every simplex with $b=0$ is active (\lk{definition.17.1.46}{Definition\nobreakspace 17.1.46\null }, \lk{construction.17.1.32}{Construction\nobreakspace 17.1.32\null }), so $A_0=\abs{\sNest_{\bullet,0}}=\NestR{n}[\bullet,0]$.
\end{proof}

\begin{theorem}[Quasi-unitality of the active inclusion]
\label{thm:emod-active-quasi-unital}
Let $n\geq0$, use \lk{notation.17.5.4}{Notation\nobreakspace 17.5.4\null }, set $X=\NestR{n}|_{\Delta^{\op}\times\Delta_{\inj}^{\op}}$, and let $i\colon A\to X$ be the realization of the inclusion $\sNest^{\mathrm{act}}\subseteq\sNest$.
Then $A\in\Cat_{\mathrm{qu}}(\mathcal C)$ (\lk{definition.14.2.5}{Definition\nobreakspace 14.2.5\null }), the restriction of $\abs{u_0}$ to $A_0$ (\lk{proposition.17.5.3}{Proposition\nobreakspace 17.5.3\null }) with the restricted endpoint equivalence $(\const,\abs{H_0})$ is a quasi-unit for $A$, and $i\colon A\to X$ is quasi-unital (\lk{section*.1634}{Definition\nobreakspace 14.2.5\null \nobreakspace\textup{{\textup  {(2)}}\null }}).
\end{theorem}
\begin{proof}[prf:emod-active-quasi-unital]
\emph{Step~1: quasi-unitality of $A$.}
The active realization is equivalent to a constant non-unital category object (\lk{section*.2217}{Lemma\nobreakspace 17.5.5\null \nobreakspace\textup{{\textup  {(iii)}}\null }}), so it is quasi-unital (\lk{corollary.14.4.8}{Corollary\nobreakspace 14.4.8\null }).

\emph{Step~2: the restricted inflation quasi-unit.}
The maps $u_0,u_1,H_0,H_1$ restrict to $\sNest^{\mathrm{act}}$ (\lk{proposition.17.5.3}{Proposition\nobreakspace 17.5.3\null }).
Its degree-zero diagram is that of $\sNest$ (\lk{definition.17.1.46}{Definition\nobreakspace 17.1.46\null }), so the restricted maps give right unit data over the same endpoint diagram by \lk{lemma.17.1.48}{Lemma\nobreakspace 17.1.48\null }.
By \lk{section*.1685}{Lemma\nobreakspace 14.4.7\null \nobreakspace\textup{{\textup  {(iii)}}\null }} they give a quasi-unit for $A$.
Since $d_1u_0^{\mathrm{act}}=\id$ and $H_0^{\mathrm{act}}$ is constant after $\mathrm{ext}_0$, the endpoint paths of this quasi-unit can be chosen to be $(\const,\abs{H_0^{\mathrm{act}}})$ (\lk{lemma.14.4.7}{Lemma\nobreakspace 14.4.7\null }).

\emph{Step~3: $i$ is quasi-unital.}
The map $i\colon A\to X$ is a morphism in $\Cat_{\mathrm{nu}}(\mathcal C)$ between quasi-unital objects (\lk{theorem.17.3.20}{Theorem\nobreakspace 17.3.20\null }), and satisfies $i_1\circ\abs{u_0^{\mathrm{act}}}=\abs{u_0}\circ i_0$ and $(i_0\times i_0)\circ(\const,\abs{H_0^{\mathrm{act}}})=(\const,\abs{H_0})\circ i_0$ by strict commutation on simplicial sets.
By \lk{proposition.17.3.27}{Proposition\nobreakspace 17.3.27\null }, $(\abs{u_0},(\const,\abs{H_0}))$ is a quasi-unit for $X$.
Hence $i$ is quasi-unital (\lk{section*.1634}{Definition\nobreakspace 14.2.5\null \nobreakspace\textup{{\textup  {(2)}}\null }}).
\end{proof}

\section{Codimension-filtered nested boxes}\label{sec:emod-codimension-filtered}

This section filters degree-zero nested boxes by the absence of codimension-$n$ strata (\lk{definition.17.6.1}{Definition\nobreakspace 17.6.1\null }) and constructs the product-with-a-line comparison (\lk{lemma.17.6.4}{Lemma\nobreakspace 17.6.4\null }), used in \lk{lemma.20.6.5}{Lemma\nobreakspace 20.6.5\null }.

\begin{definition}[Nested boxes without codimension-$n$ strata]
\label{def:emod-codimension-stratum}
Let $n\geq1$ and $b,p\geq0$, and write $\sNest_{0,b}(n)$ and $\operatorname{BoxCh}_b(n)$ for the complexes of \lk{definition.17.1.21}{Definition\nobreakspace 17.1.21\null } and \lk{construction.17.1.15}{Construction\nobreakspace 17.1.15\null } in dimension~$n$.
For $(\mathbf B,E)\in(\sNest_{0,b}(n))_p$, the \emph{codimension-$n$ stratum} of $(\mathbf B,E)$ is the union of the members of $E$ contained in $\operatorname{int}\angles{B_b}$ (\lk{notation.17.1.16}{Notation\nobreakspace 17.1.16\null }) of dimension~$p$.
Write $(\sNest^{\geq1}_{0,b}(n))_p\subseteq(\sNest_{0,b}(n))_p$ for the subset of simplices whose codimension-$n$ stratum is empty.
\end{definition}

\begin{construction}[The product-line span]
\label{con:emod-identity-sieve-span}
Let $n\geq2$ and $b,p\geq0$, and use \lk{definition.17.6.1}{Definition\nobreakspace 17.6.1\null }.
For $(\mathbf B',E')\in(\sNest_{0,b}(n-1))_p$ and $\mathbf J=(J_0\boxin\cdots\boxin J_b)\in(\operatorname{BoxCh}_b(1))_p$, put
\[
  \widetilde i_b\bigl((\mathbf B',E'),\mathbf J\bigr)=\bigl(\mathbf B'\times\mathbf J,\,E'\times J_b\bigr),
\]
where $\mathbf B'\times\mathbf J=(B'_0\times J_0\boxin\cdots\boxin B'_b\times J_b)$ and $E'\times J_b$ is the fibrewise product partition over $\Delta^p$, refined by the faces of $B'_b\times J_b$.
These maps and the first projection form the \emph{product-line span} (\lk{section*.2221}{Lemma\nobreakspace 17.6.4\null \nobreakspace\textup{{\textup  {(i)}}\null }}):
\[
  \sNest_{0,\bullet}(n-1)
  \xleftarrow{\;\pr_1\;}
  \sNest_{0,\bullet}(n-1)\times\operatorname{BoxCh}_\bullet(1)
  \xrightarrow{\;\widetilde i\;}
  \sNest^{\geq1}_{0,\bullet}(n).
\]
At $b=0$, for $((B',E'),J)\in(\sNest_{0,0}(n-1)\times\operatorname{BoxCh}_0(1))_p$ and $\alpha\in(\Delta^1)_p$ with $s=\abs{\alpha}\colon\Delta^p\to[0,1]$, using \lk{notation.17.1.2}{Notation\nobreakspace 17.1.2\null } and \lk{construction.17.1.44}{Construction\nobreakspace 17.1.44\null }, define the maps $u_0^{\mathrm{mid}}$ and $H_0^{\mathrm{mid}}$ by
\begin{equations*}[rL]
  u_0^{\mathrm{mid}}\bigl((B',E'),J\bigr)&=\bigl(u_0(B',E'),\,(J\boxin J^{+1})\bigr),\\
  H_0^{\mathrm{mid}}\bigl(((B',E'),J),\alpha\bigr)&=\bigl(H_0((B',E'),\alpha),\,J^{+(1-s)}\bigr).
\end{equations*}
\end{construction}

\begin{lemma}[Inner-box restriction creates no codimension-$n$ strata]
\label{lem:emod-sieve-subobject}
Let $n\geq1$.
For every $b\geq0$, $\sNest^{\geq1}_{0,b}(n)$ (\lk{definition.17.6.1}{Definition\nobreakspace 17.6.1\null }) is a union of connected components of $\sNest_{0,b}(n)$.
For every $b,p\geq0$, every $(\mathbf B,E)\in(\sNest^{\geq1}_{0,b}(n))_p$, and every injective $\theta\colon[b']\to[b]$, one has $\theta^*(\mathbf B,E)\in(\sNest^{\geq1}_{0,b'}(n))_p$.
Consequently, $\sNest^{\geq1}_{0,\bullet}(n)$ is a subfunctor of $\sNest_{0,\bullet}(n)$ in $\Fun(\Delta_{\inj}^{\op},\sSet)$.
\end{lemma}
\begin{proof}[prf:emod-sieve-subobject]
Let $b,p\geq0$ and $(\mathbf B,E)\in(\sNest_{0,b}(n))_p$.
Pick a chart $\phi\in(\Chart_b^{\mathrm{box}}(n))_p$ lifting $\mathbf B$, so that $F=\phi^*E\in\Norm_{n,0,p}$ on $D_{b+1}^n$ (\lk{definition.17.1.21}{Definition\nobreakspace 17.1.21\null }).
The homeomorphism $\phi$ maps the $p$-dimensional members of $F$ in $\operatorname{int}(D_{b+1}^n)\times\Delta^p$ bijectively onto the $p$-dimensional members of $E$ in $\operatorname{int}\angles{B_b}$.
For every vertex $v\in\Delta^p$, \lk{section*.1556}{Proposition\nobreakspace 13.10.1\null \nobreakspace\textup{{\textup  {(i)}}\null }} yields a face-preserving stratified PL isomorphism $F_v\times\Delta^p\xrightarrow{\cong}F$ over $\Delta^p$, so $F$ has a $p$-dimensional interior member if and only if $F_v$ has a $0$-dimensional interior stratum.
Hence $(\mathbf B,E)$ has empty codimension-$n$ stratum if and only if every vertex of $(\mathbf B,E)$ has empty codimension-$n$ stratum, so $\sNest^{\geq1}_{0,b}(n)$ is a union of connected components of $\sNest_{0,b}(n)$.

Assume now that $(\mathbf B,E)\in(\sNest^{\geq1}_{0,b}(n))_p$, and let $\theta\colon[b']\to[b]$ be injective.
Put $B'=B_{\theta(b')}$, so the family of $\theta^*(\mathbf B,E)$ is $E\|_{B'}$ (\lk{lemma.17.1.30}{Lemma\nobreakspace 17.1.30\null }).
By \lk{section*.2097}{Lemma\nobreakspace 17.1.35\null \nobreakspace\textup{{\textup  {(ii)}}\null }}, every member $K$ of $E\|_{B'}$ contained in $\operatorname{int}\angles{B'}$ is a nonempty open subset of a member $S$ of $E$ contained in $\operatorname{int}\angles{B_b}$, with $\dim K=\dim S$.
Since $(\mathbf B,E)\in(\sNest^{\geq1}_{0,b}(n))_p$, we have $\dim S>p$, hence $\dim K>p$.
Therefore $\theta^*(\mathbf B,E)\in(\sNest^{\geq1}_{0,b'}(n))_p$, and $\sNest^{\geq1}_{0,\bullet}(n)$ is a subfunctor of $\sNest_{0,\bullet}(n)$ in $\Fun(\Delta_{\inj}^{\op},\sSet)$.
\end{proof}

\needspace{8\baselineskip}
\begin{lemma}[Outward continuation and collar inflation of products with intervals]
\label{lem:emod-product-line-continuation}
Let $n\geq2$, and use \lk{construction.17.6.2}{Construction\nobreakspace 17.6.2\null }.
\begin{enumerate}[label=\textup{(\roman*)}]
  \item\ilb{item:emod-product-line-continuation-strict}
    For all $b,p\geq0$ and every $((\mathbf B',E'),\mathbf J)\in(\sNest_{0,b}(n-1)\times\operatorname{BoxCh}_b(1))_p$, one has $\widetilde i_b((\mathbf B',E'),\mathbf J)\in(\sNest^{\geq1}_{0,b}(n))_p$, and the maps $\widetilde i_b$ assemble into a morphism in $\Fun(\Delta_{\inj}^{\op},\sSet)$,
    \[
      \widetilde i\colon\sNest_{0,\bullet}(n-1)\times\operatorname{BoxCh}_\bullet(1)\longrightarrow\sNest^{\geq1}_{0,\bullet}(n).
    \]
  \item\ilb{item:emod-product-line-continuation-ext}
    For all $b,p\geq0$ and every $((\mathbf B',E'),\mathbf J)\in(\sNest_{0,b}(n-1)\times\operatorname{BoxCh}_b(1))_p$, one has the equality
    \[
      \operatorname{ext}(E'\times J_b)=\operatorname{ext}(E')\times\R.
    \]
  \item\ilb{item:emod-product-line-continuation-commute}
    The legs $\widetilde i$ and $\pr_1$ of the product-line span satisfy at $b=0$ the strict identities
    \begin{equations*}[rL1rL]
      \widetilde i_1\circ u_0^{\mathrm{mid}}&=u_0\circ\widetilde i_0,&
      \widetilde i_0\circ H_0^{\mathrm{mid}}&=H_0\circ(\widetilde i_0\times\id_{\Delta^1}),\\
      \pr_{1,1}\circ u_0^{\mathrm{mid}}&=u_0\circ\pr_{1,0},&
      \pr_{1,0}\circ H_0^{\mathrm{mid}}&=H_0\circ(\pr_{1,0}\times\id_{\Delta^1}).
    \end{equations*}
\end{enumerate}
\end{lemma}
\begin{proof}[prf:emod-product-line-continuation]
\emph{Assertion~\lk{section*.2221}{\textup{{\textup  {(i)}}\null }}.}
Let $b,p\geq0$ and $((\mathbf B',E'),\mathbf J)\in(\sNest_{0,b}(n-1)\times\operatorname{BoxCh}_b(1))_p$.
Choose charts $\phi'\in(\Chart_b^{\mathrm{box}}(n-1))_p$ lifting $\mathbf B'$ and $\psi\in(\Chart_b^{\mathrm{box}}(1))_p$ lifting $\mathbf J$ (\lk{lemma.17.1.26}{Lemma\nobreakspace 17.1.26\null }).
Then $\phi'\times\psi\in(\Chart_b^{\mathrm{box}}(n))_p$ lifts $\mathbf B'\times\mathbf J$, and $(\phi'\times\psi)^*(E'\times J_b)=(\phi'^*E')\times[-(b+1),b+1]_{\mathrm{st}}$.
After rescaling $D_{b+1}$ to $D^1$ and $D_{b+1}^n$ to $D^n$, \lk{proposition.13.8.17}{Proposition\nobreakspace 13.8.17\null } places this pullback in $\Norm_{n,0,p}^{\geq1}$ on $D_{b+1}^n$.
In particular, every interior stratum has relative spatial dimension at least~$1$, hence dimension at least $p+1$, so $E'\times J_b$ has empty codimension-$n$ stratum.
Moreover, for every $0\leq r<b$, choosing a collar width $\eta\in(0,1)$ of $D_{r+1}^{n-1}$ in $\phi'^*E'$, the factor $[-(b+1),b+1]_{\mathrm{st}}$ is constant on $(-(b+1),b+1)\supseteq[-(r+1)-\eta,r+1+\eta]$, so $D_{r+1}^n$ is collared with width $\eta$ in $(\phi'^*E')\times[-(b+1),b+1]_{\mathrm{st}}$ (\lk{definition.17.1.6}{Definition\nobreakspace 17.1.6\null }).
Hence $\widetilde i_b((\mathbf B',E'),\mathbf J)\in(\sNest^{\geq1}_{0,b}(n))_p$ (\lk{definition.17.1.21}{Definition\nobreakspace 17.1.21\null }, \lk{definition.17.6.1}{Definition\nobreakspace 17.6.1\null }).
External operators act by pullback on $\Delta^p$, which commutes with products and face refinement (\lk{section*.1382}{Lemma\nobreakspace 13.3.3\null \nobreakspace\textup{{\textup  {(ii)}}\null }}, \lk{section*.1384}{Lemma\nobreakspace 13.3.3\null \nobreakspace\textup{{\textup  {(iv)}}\null }}).
Let $\theta\colon[b']\to[b]$ be injective, and put $r=\theta(b')$.
Every fibrewise open cell of $B'_r\times J_r$ is a product over $\Delta^p$ of fibrewise open cells $C$ of $B'_r$ and $C_1$ of $J_r$, and the chart $\psi$ identifies $C_1$ with $I\times\Delta^p$ for an endpoint or an open interval $I$ (\lk{section*.2075}{Construction\nobreakspace 17.1.15\null \nobreakspace\textup{{\textup  {(2)}}\null }}).
For a connected component $K$ of the intersection of $C$ with a member of $E'$, the part of $C\times_{\Delta^p}C_1$ over $K$ is therefore homeomorphic to $K\times I$ and connected.
Hence $(E'\times J_b)\|_{B'_r\times J_r}=(E'\|_{B'_r})\times J_r$ (\lk{section*.1381}{Lemma\nobreakspace 13.3.3\null \nobreakspace\textup{{\textup  {(i)}}\null }}).
Thus $\widetilde i$ is a morphism in $\Fun(\Delta_{\inj}^{\op},\sSet)$.

\emph{Assertion~\lk{section*.2222}{\textup{{\textup  {(ii)}}\null }}.}
Let $b,p\geq0$ and $((\mathbf B',E'),\mathbf J)\in(\sNest_{0,b}(n-1)\times\operatorname{BoxCh}_b(1))_p$.
Put $B=B'_b\times J_b$, $V=\operatorname{ext}(E')\times\R$, and $V'=\operatorname{ext}(E'\times J_b)$.
By Assertion~\lk{section*.2221}{\textup{{\textup  {(i)}}\null }} and \lk{lemma.17.1.33}{Lemma\nobreakspace 17.1.33\null }, $V'$ is flagged-stratified, $B$ is fibrewise collared in $V'$, and $V'$ is translation-invariant at the ends of every coordinate, hence clamp-invariant beyond $B$ (\lk{section*.2099}{Lemma\nobreakspace 17.1.37\null \nobreakspace\textup{{\textup  {(i)}}\null }}).
Every member $T\times\R$ of $V$ is connected.

Let $(x',x_n,q)\in\R^{n-1}\times\R\times\Delta^p$.
Fibrewise clamping onto $B$ (\lk{notation.17.1.16}{Notation\nobreakspace 17.1.16\null }) is given by
\[
  \clamp_{\angles{B}}(x',x_n,q)=\bigl(\clamp_{B'_b(q)}(x'),\,\clamp_{J_b(q)}(x_n),\,q\bigr).
\]
Because $\operatorname{ext}(E')$ is clamp-invariant beyond $B'_b$ (\lk{section*.2092}{Lemma\nobreakspace 17.1.33\null \nobreakspace\textup{{\textup  {(i)}}\null }}, \lk{section*.2099}{Lemma\nobreakspace 17.1.37\null \nobreakspace\textup{{\textup  {(i)}}\null }}), $(x',q)$ and $(\clamp_{B'_b(q)}(x'),q)$ lie in one member $T$ of $\operatorname{ext}(E')$, so $(x',x_n,q)$ and $\clamp_{\angles{B}}(x',x_n,q)$ lie in $T\times\R$.
Hence $V$ is clamp-invariant beyond $B$.

Choose $\delta_0>0$ as in \lk{lemma.17.1.33}{Lemma\nobreakspace 17.1.33\null } both for $(\mathbf B',E')$ and for $(\mathbf B'\times\mathbf J,E'\times J_b)$.
Fix $(J',\epsilon)\in\cF_n$ and $q\in\Delta^p$.
Every segment in direction $x_n$ inside $W_{J',\delta_0}^\epsilon(B(q))\times\{q\}$ stays in one member $T\times\R$ of $V$.
Set $\epsilon'=\epsilon|_{J'\setminus\{n\}}$.
For every $j\in J'\setminus\{n\}$, a segment in direction $x_j$ inside $W_{J',\delta_0}^\epsilon(B(q))\times\{q\}$ projects to a segment in direction $x_j$ inside $W_{J'\setminus\{n\},\delta_0}^{\epsilon'}(B'_b(q))\times\{q\}$.
The projected segment lies in one member $T$ of $\operatorname{ext}(E')$ (\lk{section*.2093}{Lemma\nobreakspace 17.1.33\null \nobreakspace\textup{{\textup  {(ii)}}\null }}, \lk{section*.2057}{Lemma\nobreakspace 17.1.7\null \nobreakspace\textup{{\textup  {(i)}}\null }}), so the original segment lies in $T\times\R$.
Thus $B$ is fibrewise collared in $V$ with width $\delta_0$.

Write $K\times\operatorname{int}(J_b)=\{(x',x_n,q):(x',q)\in K,\ x_n\in\operatorname{int}(J_b(q))\}$ for each $K\subseteq\operatorname{int}\angles{B'_b}$.
For every member $T$ of $\operatorname{ext}(E')$, $T$ is a PL manifold (\lk{section*.1296}{Proposition\nobreakspace 11.2.31\null \nobreakspace\textup{{\textup  {(i)}}\null }}), so its open subset $T\cap\operatorname{int}\angles{B'_b}$ is locally connected and its connected components $K$ are open in it.
Affine rescaling of $x_n$ identifies $K\times\operatorname{int}(J_b)$ with $K\times(0,1)$, so each $K\times\operatorname{int}(J_b)$ is connected and open in $(T\times\R)\cap\operatorname{int}\angles{B}$.
Hence the connected components of $(T\times\R)\cap\operatorname{int}\angles{B}$ are the sets $K\times\operatorname{int}(J_b)$ for the connected components $K$ of $T\cap\operatorname{int}\angles{B'_b}$.
These $K$ are the members of $E'$ in $\operatorname{int}\angles{B'_b}$ (\lk{construction.17.1.32}{Construction\nobreakspace 17.1.32\null }), so these sets $K\times\operatorname{int}(J_b)$ are the members of $E'\times J_b$ in $\operatorname{int}\angles{B}$, which are also the connected components of $T''\cap\operatorname{int}\angles{B}$ for $T''\in V'$ (\lk{construction.17.1.32}{Construction\nobreakspace 17.1.32\null }).
Applying \lk{lemma.17.1.38}{Lemma\nobreakspace 17.1.38\null } therefore yields $V=V'$.

\emph{Assertion~\lk{section*.2223}{\textup{{\textup  {(iii)}}\null }}.}
Let $((B',E'),J)\in(\sNest_{0,0}(n-1)\times\operatorname{BoxCh}_0(1))_p$ and $\alpha\in(\Delta^1)_p$ with $s=\abs{\alpha}$.
Because box inflation is coordinatewise (\lk{notation.17.1.2}{Notation\nobreakspace 17.1.2\null }), $(B'\times J)^{+r}=B'^{+r}\times J^{+r}$ for $r=1$ and $r=1-s$.
By \lk{construction.17.1.44}{Construction\nobreakspace 17.1.44\null } and \lk{construction.17.6.2}{Construction\nobreakspace 17.6.2\null }, we have
\begin{equations*}[rL]
  u_0\bigl(\widetilde i_0((B',E'),J)\bigr)&=\bigl((B'\times J\boxin B'^{+1}\times J^{+1}),\,\operatorname{ext}(E'\times J)\|_{B'^{+1}\times J^{+1}}\bigr),\\
  \widetilde i_1\bigl(u_0^{\mathrm{mid}}((B',E'),J)\bigr)&=\bigl((B'\times J\boxin B'^{+1}\times J^{+1}),\,(\operatorname{ext}(E')\|_{B'^{+1}})\times J^{+1}\bigr).
\end{equations*}
By Assertion~\lk{section*.2222}{\textup{{\textup  {(ii)}}\null }}, $\operatorname{ext}(E'\times J)=\operatorname{ext}(E')\times\R$.
Every fibrewise open cell of $B'^{+1}\times J^{+1}$ is a product $C\times C_1$ of fibrewise open cells of $B'^{+1}$ and $J^{+1}$, and $C_1\cong I\times\Delta^p$ over $\Delta^p$ for an endpoint or an open interval $I$.
As in Assertion~\lk{section*.2222}{\textup{{\textup  {(ii)}}\null }}, for every member $T$ of $\operatorname{ext}(E')$, the connected components of $(T\times\R)\cap(C\times C_1)$ are the sets $K\times C_1$ for the connected components $K$ of $T\cap C$, which are the members of $(\operatorname{ext}(E')\|_{B'^{+1}})\times J^{+1}$ refined by the faces of $B'^{+1}\times J^{+1}$.
Hence $\widetilde i_1\circ u_0^{\mathrm{mid}}=u_0\circ\widetilde i_0$.
Replacing $1$ by $1-s$ gives $\widetilde i_0\circ H_0^{\mathrm{mid}}=H_0\circ(\widetilde i_0\times\id_{\Delta^1})$.
The two identities for $\pr_1$ hold by \lk{construction.17.6.2}{Construction\nobreakspace 17.6.2\null }.
\end{proof}

\endgroup 
\begingroup 
\nn{}

\chapter{Escaping pasting diagrams}\label{chap:escfam}

In an escape family $E$ over $\DSt{k}\times P$, a stratum may leave every compact subset of $\R^n$ as the parameter approaches a lower row of $\DSt{k}$.
On each row, the lower skeleton projections are proper (\lk{theorem.18.2.5}{Theorem\nobreakspace 18.2.5\null }).
A flagged-stratified family $E$ over $\DSt{k}\times P$ with flag-compact fibres is an escape family if and only if, for every $0\leq j\leq k$, $E$ is a stratified PL product over $\Row_j^k\times P$ (\lk{theorem.18.2.5}{Theorem\nobreakspace 18.2.5\null }).
Every escape family $E$ over $\DSt{k}\times P$ admits a stratified PL isomorphism $E_{p_0}\times P\xrightarrow{\cong}E$ over $\DSt{k}\times P$ restricting to the identity over $p_0$ (\lk{theorem.18.2.6}{Theorem\nobreakspace 18.2.6\null }).
For every $k\geq0$, the simplicial set $\Past^+(\FlagR{n}\times\DSt{k}\times\Delta^\bullet)$ is a Kan complex.
The realizations of these Kan complexes form a simplicial space $\PastR[+]{n}$ with a map $\PastR{n}\to\PastR[+]{n}$ (\lk{theorem.18.4.2}{Theorem\nobreakspace 18.4.2\null }).
For an admissible PL flag chart $e$ of $Y\in\Past(\FlagR{n})$ and a zoom parameter $\varphi\in\mathcal Z_1(e)_p$, the zoom family $Z(e,\varphi)$ is an escape family over $\DSt{1}\times\Delta^p$ with fibre $e^*Y$ at $(e_0,s)$ and $Y$ at $(e_1,s)$ for every $s\in\Delta^p$ (\lk{lemma.18.3.10}{Lemma\nobreakspace 18.3.10\null }).
The inert morphisms of $\PastR[+]{n}$ are the points of the path components of $\PastR[+]{n}_1$ that contain a zoom (\lk{definition.18.4.5}{Definition\nobreakspace 18.4.5\null }).

This chapter relies on \lk{section.A.9}{Section\nobreakspace A.9\null } and \lk{section.A.11}{Section\nobreakspace A.11\null } of the literature appendix.

\section{Compact families, flag pullbacks, and row restrictions}\label{sec:escfam-compact-pullbacks}

Compact pasting families form a bisimplicial subset of escape families (\lk{theorem.18.1.1}{Theorem\nobreakspace 18.1.1\null }).
Escape families are stable under PL flag homeomorphisms over the base (\lk{lemma.18.1.15}{Lemma\nobreakspace 18.1.15\null }) and under restriction to a parameter polytope contained in one row (\lk{lemma.18.1.20}{Lemma\nobreakspace 18.1.20\null }).
Let $\Phi\colon\R^n\times B\xrightarrow{\cong}\Omega$ be a PL flag isomorphism over $B=\DSt{k}\times P$ onto a union $\Omega=\bigcup_j(U_j\times\Row_j^k\times P)$ with every $U_j\subseteq\R^n$ open.
If every fibre of $\Phi^*(Y;\Omega)$ is flag-compact, then $\Phi^*(Y;\Omega)$ is an escape family (\lk{lemma.18.1.17}{Lemma\nobreakspace 18.1.17\null }).

\begin{theorem}[Compact pasting families form a bisimplicial subset of escape families]
\label{thm:escfam-compact-is-escape}
For every $n\geq0$, the inclusions
\[
  \Past(\FlagR{n}\times\DSt{k}\times\Delta^p)\subseteq\Past^+(\FlagR{n}\times\DSt{k}\times\Delta^p)
\]
of \lk{theorem.13.10.4}{Theorem\nobreakspace 13.10.4\null }, for $k,p\geq0$, commute with the face and degeneracy operators of \lk{construction.13.9.2}{Construction\nobreakspace 13.9.2\null } (\lk{section*.1384}{Lemma\nobreakspace 13.3.3\null \nobreakspace\textup{{\textup  {(iv)}}\null }}); hence they form a bisimplicial subset
\[
  \Past(\FlagR{n}\times\DSt{\bullet}\times\Delta^\bullet)\subseteq\Past^+(\FlagR{n}\times\DSt{\bullet}\times\Delta^\bullet).
\]
\end{theorem}
\begin{proof}[prf:escfam-compact-is-escape]
For every $n\geq0$, the face and degeneracy operators of both bisimplicial sets act by the same row-refined base change (\lk{construction.13.9.2}{Construction\nobreakspace 13.9.2\null }, \lk{section*.1384}{Lemma\nobreakspace 13.3.3\null \nobreakspace\textup{{\textup  {(iv)}}\null }}), so the levelwise inclusions of \lk{theorem.13.10.4}{Theorem\nobreakspace 13.10.4\null } commute with every face and degeneracy operator.
\end{proof}

\begin{notation}[Coordinate tails]
\label{not:escfam-coordinates}
For $x=(x_1,\ldots,x_n)\in\R^n$ and $1\leq i\leq n$, write $x_{<i}=(x_1,\ldots,x_{i-1})$, $x_{\leq i}=(x_1,\ldots,x_i)$, $x_{>i}=(x_{i+1},\ldots,x_n)$, and $x_{\geq i}=(x_i,\ldots,x_n)$.
\end{notation}

\begin{definition}[The simplicial group of PL flag homeomorphisms]
\label{def:escfam-flag-homeo-group}
Let $n\geq1$ and $k\geq0$.
Let $\FlHomeo_{n,k}$ be the simplicial group whose $p$-simplices are the PL flag homeomorphisms of $\R^n\times\Delta^k\times\Delta^p$ over $\Delta^k\times\Delta^p$ (\lk{definition.13.2.3}{Definition\nobreakspace 13.2.3\null }), with composition as group law (\lk{corollary.13.2.8}{Corollary\nobreakspace 13.2.8\null }) and simplicial operators given by pullback along affine maps of simplices.
Put $\FlHomeo_n=\FlHomeo_{n,0}$.
\end{definition}

\begin{construction}[Median clamping]
\label{con:escfam-median-clamp}
Let $n\geq1$ and fix the following data:
\begin{enumerate}[label=\textup{(\arabic*)}]
  \item a polyhedron $P$ (\lk{definition.11.1.6}{Definition\nobreakspace 11.1.6\null });
  \item a PL map $h\colon\R^n\times P\to\R^n$ of the form $h(x,p)=(h_1(x_{\geq1},p),\ldots,h_n(x_n,p))$ (\lk{notation.18.1.2}{Notation\nobreakspace 18.1.2\null }), with $h_i(-,x_{>i},p)$ strictly increasing for every $1\leq i\leq n$ and each fixed $(x_{>i},p)$;
  \item a PL map $r\colon P\to[0,\infty)$.
\end{enumerate}
The \emph{median clamp} of $h$ by $r$ is the map $\Med(h,r)\colon\R^n\times P\to\R^n$ whose coordinates are given, for every $1\leq i\leq n$ and every $(x,p)\in\R^n\times P$, by
\[
  \Med(h,r)_i(x,p)=\max\bigl\{x_i-r(p),\;\min\{h_i(x_{\geq i},p),\,x_i+r(p)\}\bigr\}.
\]
\end{construction}

\begin{lemma}[Median clamps are PL flag homeomorphisms]
\label{lem:escfam-median-clamp}
Let $n\geq1$, $P$, $h$, $r$, and $\Med(h,r)$ be as in \lk{construction.18.1.4}{Construction\nobreakspace 18.1.4\null }.
Then:
\begin{enumerate}[label=\textup{(\roman*)}]
  \item\ilb{item:escfam-median-clamp-homeo} The map $(x,p)\mapsto(\Med(h,r)(x,p),p)$ is a PL flag homeomorphism of $\R^n\times P$ over $P$, and for every PL map $f\colon P'\to P$ and every $(x,p')\in\R^n\times P'$,
  \[
    \Med(f^*h,r\circ f)(x,p')=\Med(h,r)\bigl(x,f(p')\bigr),
  \]
  where $(f^*h)(x,p')=h(x,f(p'))$.
  \item\ilb{item:escfam-median-clamp-fix} For every $(x,p)\in\R^n\times P$, if $h(x,p)=x$, then $\Med(h,r)(x,p)=x$.
  \item\ilb{item:escfam-median-clamp-agree} For every $(x,p)\in\R^n\times P$, if $\abs{h_i(x_{\geq i},p)-x_i}\leq r(p)$ for every $1\leq i\leq n$, then $\Med(h,r)(x,p)=h(x,p)$.
  \item\ilb{item:escfam-median-clamp-zero} For every $(x,p)\in\R^n\times P$, if $r(p)=0$, then $\Med(h,r)(x,p)=x$.
\end{enumerate}
\end{lemma}
\begin{proof}[prf:escfam-median-clamp]
\emph{Assertion~\lk{section*.2226}{\textup{{\textup  {(i)}}\null }}.}
The maps $+,-,\min,\max\colon\R^2\to\R$ are linear on each of the closed half-planes $\{u\leq v\}$ and $\{u\geq v\}$, which are closed subpolyhedra of $\R^2$ (\lk{lemma.11.1.24}{Lemma\nobreakspace 11.1.24\null }), hence are PL (\lk{section*.1266}{Lemma\nobreakspace 11.1.38\null \nobreakspace\textup{{\textup  {(ii)}}\null }}).
Each coordinate $\Med(h,r)_i\colon\R^n\times P\to\R$ is obtained by composing pairings of the PL maps $(x,p)\mapsto x_i$, $(x,p)\mapsto h_i(x_{\geq i},p)$, and $(x,p)\mapsto r(p)$ (\lk{lemma.11.1.23}{Lemma\nobreakspace 11.1.23\null }, \lk{lemma.11.1.24}{Lemma\nobreakspace 11.1.24\null }) with $+,-,\min,\max$ (\lk{section*.1241}{Lemma\nobreakspace 11.1.13\null \nobreakspace\textup{{\textup  {(ii)}}\null }}), so $\Med(h,r)$ and $(x,p)\mapsto(\Med(h,r)(x,p),p)$ are PL (\lk{lemma.11.1.24}{Lemma\nobreakspace 11.1.24\null }).
For every $1\leq i\leq n$ and every $(x,p)\in\R^n\times P$, $\Med(h,r)_i(x,p)$ depends only on $(x_{\geq i},p)$.
Fix $1\leq i\leq n$ and $(x_{>i},p)\in\R^{n-i}\times P$.
The map $x_i\mapsto\Med(h,r)_i(x_i,x_{>i},p)$ is a pointwise maximum and minimum of the three strictly increasing continuous functions $x_i-r(p)$, $h_i(x_i,x_{>i},p)$, and $x_i+r(p)$, hence is continuous and strictly increasing.
Because $r(p)\geq0$, for every $x_i\in\R$ we have $\abs{\Med(h,r)_i(x_i,x_{>i},p)-x_i}\leq r(p)$, so $\lim_{x_i\to\pm\infty}\Med(h,r)_i(x_i,x_{>i},p)=\pm\infty$.
Hence $x_i\mapsto\Med(h,r)_i(x_i,x_{>i},p)$ is surjective onto $\R$.
Given a target $(y,p)\in\R^n\times P$, solve $y_i=\Med(h,r)_i(x_{\geq i},p)$ successively from $i=n$ down to $i=1$.
Each equation has a unique solution for $x_i$ by the strict increase and surjectivity at the fixed suffix and parameter.
The map $(x,p)\mapsto(\Med(h,r)(x,p),p)$ is therefore a surjective PL flag isomorphism over $P$ into the open box $\R^n$ (\lk{definition.13.2.3}{Definition\nobreakspace 13.2.3\null }).
Applying \lk{lemma.13.2.7}{Lemma\nobreakspace 13.2.7\null } to that map gives its PL inverse over $P$.
For every PL map $f\colon P'\to P$ and every $(x,p')\in\R^n\times P'$, substituting $(x,f(p'))$ into the coordinate formula of \lk{construction.18.1.4}{Construction\nobreakspace 18.1.4\null } gives $\Med(f^*h,r\circ f)(x,p')=\Med(h,r)(x,f(p'))$.

\emph{Assertion~\lk{section*.2228}{\textup{{\textup  {(iii)}}\null }}.}
Let $(x,p)\in\R^n\times P$ satisfy $\abs{h_i(x_{\geq i},p)-x_i}\leq r(p)$ for every $1\leq i\leq n$.
For every $1\leq i\leq n$, we have $x_i-r(p)\leq h_i(x_{\geq i},p)\leq x_i+r(p)$, so $\min\{h_i(x_{\geq i},p),x_i+r(p)\}=h_i(x_{\geq i},p)$ and $\Med(h,r)_i(x,p)=\max\{x_i-r(p),h_i(x_{\geq i},p)\}=h_i(x_{\geq i},p)$.
Hence $\Med(h,r)(x,p)=h(x,p)$.

\emph{Assertion~\lk{section*.2227}{\textup{{\textup  {(ii)}}\null }}.}
If $h(x,p)=x$, then for every $1\leq i\leq n$ we have $\abs{h_i(x_{\geq i},p)-x_i}=0\leq r(p)$, so~\lk{section*.2228}{\textup{{\textup  {(iii)}}\null }} gives $\Med(h,r)(x,p)=h(x,p)=x$.

\emph{Assertion~\lk{section*.2229}{\textup{{\textup  {(iv)}}\null }}.}
If $r(p)=0$, then for every $1\leq i\leq n$ we have $x_i\leq\Med(h,r)_i(x,p)\leq x_i$, so $\Med(h,r)(x,p)=x$.
\end{proof}

\begin{construction}[Bounded-displacement clamping]
\label{con:escfam-clamping-operator}
Let $a\colon[0,1)\to[0,\infty)$ be the locally finite PL function that, for every integer $m\geq1$, is affine on $[1-\tfrac1m,1-\tfrac1{m+1}]$ with
\[
  a\Bigl(1-\frac1m\Bigr)=m-1.
\]
Let $n\geq1$ and fix the following data:
\begin{enumerate}[label=\textup{(\arabic*)}]
  \item a polyhedron $P$ (\lk{definition.11.1.6}{Definition\nobreakspace 11.1.6\null });
  \item a PL map $h\colon\R^n\times P\to\R^n$ such that $(x,p)\mapsto(h(x,p),p)$ is a PL flag homeomorphism of $\R^n\times P$ over $P$ (\lk{definition.13.2.3}{Definition\nobreakspace 13.2.3\null }), with upper-triangular form $h(x,p)=(h_1(x_{\geq1},p),\ldots,h_n(x_n,p))$ (\lk{notation.18.1.2}{Notation\nobreakspace 18.1.2\null });
  \item a PL map $s\colon P\to[0,1]$.
\end{enumerate}
The \emph{bounded-displacement clamping} of $h$ by $s$ is the map $\operatorname{Clamp}(h,s)\colon\R^n\times P\to\R^n$ given, for every $(x,p)\in\R^n\times P$, by
\[
  \operatorname{Clamp}(h,s)(x,p)=
  \left\{\begin{equations*}[l'l][t]
    \Med\bigl(h(-,p),\,a(s(p))\bigr)(x), & s(p)<1,\\
    h(x,p), & s(p)=1,
  \end{equations*}\right.
\]
where $h(-,p)\colon\R^n\to\R^n$ is viewed as a PL flag isomorphism over $\{\bullet\}$ (\lk{construction.18.1.4}{Construction\nobreakspace 18.1.4\null }).
\end{construction}

\begin{lemma}[Clamping is a PL flag homeomorphism from the identity to $h$]
\label{lem:escfam-clamping-properties}
Let $n\geq1$, $P$, $h$, $s$, and $\operatorname{Clamp}(h,s)$ be as in \lk{construction.18.1.6}{Construction\nobreakspace 18.1.6\null }.
Then:
\begin{enumerate}[label=\textup{(\roman*)}]
  \item\ilb{item:escfam-clamping-properties-pl-homeo} The map $(x,p)\mapsto(\operatorname{Clamp}(h,s)(x,p),p)$ is a PL flag homeomorphism of $\R^n\times P$ over $P$, and for every PL map $f\colon P'\to P$ and every $(x,p')\in\R^n\times P'$,
  \[
    \operatorname{Clamp}(f^*h,s\circ f)(x,p')=\operatorname{Clamp}(h,s)\bigl(x,f(p')\bigr),
  \]
  where $(f^*h)(x,p')=h(x,f(p'))$.
  \item\ilb{item:escfam-clamping-properties-fix} For every $(x,p)\in\R^n\times P$, if $h(x,p)=x$, then $\operatorname{Clamp}(h,s)(x,p)=x$.
  \item\ilb{item:escfam-clamping-properties-endpoints} For every $(x,p)\in\R^n\times P$, if $s(p)=0$ then $\operatorname{Clamp}(h,s)(x,p)=x$, and if $s(p)=1$ then $\operatorname{Clamp}(h,s)(x,p)=h(x,p)$.
\end{enumerate}
\end{lemma}
\begin{proof}[prf:escfam-clamping-properties]
By \lk{construction.18.1.6}{Construction\nobreakspace 18.1.6\null }, $a(0)=0$, for every $u\in[0,1)$ we have $a(u)\geq0$, and $\lim_{u\to1^-}a(u)=+\infty$.

\emph{Assertion~\lk{section*.2231}{\textup{{\textup  {(i)}}\null }}.}
\emph{Step~1: $\operatorname{Clamp}(h,s)$ is PL.}
Fix $(x_0,p_0)\in\R^n\times P$; there are two cases:
\begin{enumerate}[label=\textup{(\arabic*)}]
  \item If $s(p_0)<1$, choose an open neighbourhood $V\subseteq P$ of $p_0$ and an integer $m\geq2$ such that, for every $p\in V$, $s(p)\leq1-\tfrac1m$.
  Then $s|_V\colon V\to[0,1]$ is PL for the induced PL structure on $V$ (\lk{definition.11.1.16}{Definition\nobreakspace 11.1.16\null }, \lk{section*.1241}{Lemma\nobreakspace 11.1.13\null \nobreakspace\textup{{\textup  {(ii)}}\null }}) and corestricts to a PL map $V\to[0,1-\tfrac1m]$ (\lk{lemma.11.1.24}{Lemma\nobreakspace 11.1.24\null }), while $a|_{[0,1-\tfrac1m]}\colon[0,1-\tfrac1m]\to[0,\infty)$ is a finite compact gluing of affine maps, hence PL (\lk{proposition.A.11.2}{Proposition\nobreakspace A.11.2\null }).
  Therefore $a\circ s|_V\colon V\to[0,\infty)$ is PL (\lk{section*.1241}{Lemma\nobreakspace 11.1.13\null \nobreakspace\textup{{\textup  {(ii)}}\null }}), and $\operatorname{Clamp}(h,s)|_{\R^n\times V}=\Med(h|_{\R^n\times V},a\circ s|_V)$.
  Hence $\operatorname{Clamp}(h,s)$ is PL on $\R^n\times V$ (\lk{section*.2226}{Lemma\nobreakspace 18.1.5\null \nobreakspace\textup{{\textup  {(i)}}\null }}).
  \item If $s(p_0)=1$, note that $P$ has a locally finite triangulation (\lk{definition.11.1.6}{Definition\nobreakspace 11.1.6\null }) and is therefore locally compact; choose compact neighbourhoods $K_x\subseteq\R^n$ of $x_0$ and $K_p\subseteq P$ of $p_0$.
  Since for every $1\leq i\leq n$ the displacement $(x,p)\mapsto\abs{h_i(x_{\geq i},p)-x_i}$ is continuous on the compact set $K_x\times K_p$, there exists $M>0$ such that, for every $(x,p)\in K_x\times K_p$ and every $1\leq i\leq n$, $\abs{h_i(x_{\geq i},p)-x_i}\leq M$.
  Since $\lim_{u\to1^-}a(u)=+\infty$ and $s(p_0)=1$, choose an open neighbourhood $V\subseteq K_p$ of $p_0$ such that, for every $p\in V$, either $s(p)=1$ or $a(s(p))>M$.
  For every $(x,p)\in\operatorname{int}(K_x)\times V$ with $s(p)<1$, \lk{section*.2228}{Lemma\nobreakspace 18.1.5\null \nobreakspace\textup{{\textup  {(iii)}}\null }} gives $\operatorname{Clamp}(h,s)(x,p)=h(x,p)$; the same equality holds when $s(p)=1$.
  Hence $\operatorname{Clamp}(h,s)=h$ on the open neighbourhood $\operatorname{int}(K_x)\times V$ of $(x_0,p_0)$, so $\operatorname{Clamp}(h,s)$ is PL there (\lk{definition.11.1.16}{Definition\nobreakspace 11.1.16\null }, \lk{section*.1241}{Lemma\nobreakspace 11.1.13\null \nobreakspace\textup{{\textup  {(ii)}}\null }}).
\end{enumerate}
Since $\operatorname{Clamp}(h,s)$ agrees with a PL map on an open neighbourhood of every point of $\R^n\times P$, it is continuous and therefore PL on $\R^n\times P$ (\lk{section*.1265}{Lemma\nobreakspace 11.1.38\null \nobreakspace\textup{{\textup  {(i)}}\null }}).

\emph{Step~2: $(x,p)\mapsto(\operatorname{Clamp}(h,s)(x,p),p)$ is a PL flag homeomorphism.}
For every $p\in P$, the slice $\operatorname{Clamp}(h,s)(-,p)\colon\R^n\to\R^n$ equals $h(-,p)$ when $s(p)=1$ and $\Med(h(-,p),a(s(p)))$ when $s(p)<1$.
In both cases, it is a PL flag homeomorphism of $\R^n$ (\lk{definition.13.2.3}{Definition\nobreakspace 13.2.3\null }, \lk{section*.2226}{Lemma\nobreakspace 18.1.5\null \nobreakspace\textup{{\textup  {(i)}}\null }}).
Together with Step~1, this shows that $(x,p)\mapsto(\operatorname{Clamp}(h,s)(x,p),p)$ is a PL flag homeomorphism of $\R^n\times P$ over $P$ (\lk{definition.13.2.3}{Definition\nobreakspace 13.2.3\null }, \lk{lemma.13.2.7}{Lemma\nobreakspace 13.2.7\null }).

\emph{Step~3: naturality.}
For every PL map $f\colon P'\to P$ and every $(x,p')\in\R^n\times P'$, substituting $(x,f(p'))$ into \lk{construction.18.1.6}{Construction\nobreakspace 18.1.6\null } gives $\operatorname{Clamp}(f^*h,s\circ f)(x,p')=\operatorname{Clamp}(h,s)(x,f(p'))$.

\emph{Assertion~\lk{section*.2232}{\textup{{\textup  {(ii)}}\null }}.}
Let $(x,p)\in\R^n\times P$ satisfy $h(x,p)=x$.
If $s(p)=1$, then $\operatorname{Clamp}(h,s)(x,p)=h(x,p)=x$.
If $s(p)<1$, then \lk{section*.2227}{Lemma\nobreakspace 18.1.5\null \nobreakspace\textup{{\textup  {(ii)}}\null }} gives $\operatorname{Clamp}(h,s)(x,p)=x$.

\emph{Assertion~\lk{section*.2233}{\textup{{\textup  {(iii)}}\null }}.}
Let $(x,p)\in\R^n\times P$.
If $s(p)=0$, then $a(0)=0$, so \lk{section*.2229}{Lemma\nobreakspace 18.1.5\null \nobreakspace\textup{{\textup  {(iv)}}\null }} gives $\operatorname{Clamp}(h,s)(x,p)=x$.
If $s(p)=1$, then $\operatorname{Clamp}(h,s)(x,p)=h(x,p)$ by \lk{construction.18.1.6}{Construction\nobreakspace 18.1.6\null }.
\end{proof}

\begin{lemma}[Simplicial groups closed under clamping are contractible]
\label{lem:escfam-clamping-contraction}
Let $n\geq1$, let $Q$ be a polyhedron (\lk{definition.11.1.6}{Definition\nobreakspace 11.1.6\null }), and let $\mathcal G$ be a simplicial subgroup of the simplicial group whose $p$-simplices are the PL flag homeomorphisms of $\R^n\times Q\times\Delta^p$ over $Q\times\Delta^p$ (\lk{definition.13.2.3}{Definition\nobreakspace 13.2.3\null }, \lk{corollary.13.2.8}{Corollary\nobreakspace 13.2.8\null }), with simplicial operators given by pullback along affine maps of simplices.
Identify $\Delta^1$ with $[0,1]$ via $t\mapsto t_1$.
Suppose that, for every $p\geq0$, every $\Phi\in\mathcal G_p$ with spatial component $h=\pr_{\R^n}\circ\Phi$, and every $\alpha\in(\Delta^1)_p$, the PL flag homeomorphism
\[
  (x,v,s)\longmapsto\bigl(\operatorname{Clamp}(h,\abs{\alpha}\circ\pr_{\Delta^p})(x,v,s),\,v,\,s\bigr)
\]
of \lk{construction.18.1.6}{Construction\nobreakspace 18.1.6\null } and \lk{section*.2231}{Lemma\nobreakspace 18.1.7\null \nobreakspace\textup{{\textup  {(i)}}\null }} belongs to $\mathcal G_p$.
Then $\mathcal G\to\Delta^0$ is a trivial Kan fibration.
\end{lemma}
\begin{proof}[prf:escfam-clamping-contraction]
By \lk{proposition.A.9.1}{Proposition\nobreakspace A.9.1\null }, $\mathcal G$ is a Kan complex, and it is nonempty since it contains $\id_{\R^n\times Q\times\Delta^0}$.
For every $p\geq0$, every $\Phi\in\mathcal G_p$ with spatial component $h=\pr_{\R^n}\circ\Phi$, and every $\alpha\in(\Delta^1)_p$, define $F(\Phi,\alpha)\in\mathcal G_p$ by setting, for every $(x,v,s)\in\R^n\times Q\times\Delta^p$,
\[
  F(\Phi,\alpha)(x,v,s)=\bigl(\operatorname{Clamp}(h,\abs{\alpha}\circ\pr_{\Delta^p})(x,v,s),\,v,\,s\bigr).
\]
For every monotone map $\theta\colon[p']\to[p]$, we have $\abs{\alpha}\circ\abs{\theta}=\abs{\theta^*\alpha}$ (\lk{lemma.11.4.9}{Lemma\nobreakspace 11.4.9\null }), so \lk{section*.2231}{Lemma\nobreakspace 18.1.7\null \nobreakspace\textup{{\textup  {(i)}}\null }} gives $\theta^*(F(\Phi,\alpha))=F(\theta^*\Phi,\theta^*\alpha)$.
By \lk{section*.2233}{Lemma\nobreakspace 18.1.7\null \nobreakspace\textup{{\textup  {(iii)}}\null }}, $F\colon\mathcal G\times\Delta^1\to\mathcal G$ is a simplicial homotopy from the constant map at the identity to $\id_{\mathcal G}$.
Since realization preserves finite products (\lk{proposition.A.9.8}{Proposition\nobreakspace A.9.8\null }), $\abs{F}\colon\abs{\mathcal G}\times[0,1]\to\abs{\mathcal G}$ is a homotopy from a constant map to the identity, and $\abs{\mathcal G}$ is contractible.
Hence the Kan fibration $\mathcal G\to\Delta^0$ is a weak equivalence (\lk{proposition.A.9.9}{Proposition\nobreakspace A.9.9\null }), and therefore a trivial Kan fibration.
\end{proof}

\begin{lemma}[PL flag homeomorphism groups are contractible]
\label{lem:escfam-flag-homeo-contractible}
Let $n\geq1$ and $k\geq0$, and use \lk{definition.18.1.3}{Definition\nobreakspace 18.1.3\null }.
\begin{enumerate}[label=\textup{(\roman*)}]
  \item\ilb{item:escfam-flag-homeo-contractible-trivial} The map $\FlHomeo_{n,k}\to\Delta^0$ is a trivial Kan fibration.
\end{enumerate}
\end{lemma}
\begin{proof}[prf:escfam-flag-homeo-contractible]
By \lk{section*.2231}{Lemma\nobreakspace 18.1.7\null \nobreakspace\textup{{\textup  {(i)}}\null }}, the simplicial group $\FlHomeo_{n,k}$ satisfies the closure hypothesis of \lk{lemma.18.1.8}{Lemma\nobreakspace 18.1.8\null } with $Q=\Delta^k$.
Hence $\FlHomeo_{n,k}\to\Delta^0$ is a trivial Kan fibration.
In particular, $\FlHomeo_{n,k}$ and $\FlHomeo_n=\FlHomeo_{n,0}$ are contractible Kan complexes.

\end{proof}

\begin{construction}[The clamping path of a flag homeomorphism]
\label{con:escfam-clamping-path}
Let $n\geq1$, $k,p\geq0$, and let $\Phi\in(\FlHomeo_{n,k})_p$ (\lk{definition.18.1.3}{Definition\nobreakspace 18.1.3\null }) with spatial component $h=\pr_{\R^n}\circ\Phi$.
Put $P=\Delta^k\times\Delta^p\times[0,1]_u$, and define $h'\colon\R^n\times P\to\R^n$ and $s\colon P\to[0,1]$ by setting, for every $(x,\lambda,q,u)\in\R^n\times P$,
\[
  h'(x,\lambda,q,u)=h(x,\lambda,q),
  \qquad
  s(\lambda,q,u)=\min\{1,2u\}.
\]
The \emph{clamping path} of $\Phi$ is the family $H_u(x,\lambda,q)=\operatorname{Clamp}(h',s)(x,\lambda,q,u)$ (\lk{construction.18.1.6}{Construction\nobreakspace 18.1.6\null }).
\end{construction}

\begin{lemma}[The clamping path joins the identity to $h$ and fixes the fixed points of $h$]
\label{lem:escfam-clamping-path}
Let $n\geq1$, $k,p\geq0$, $\Phi$, $h$, $P$, and $H_u$ be as in \lk{construction.18.1.10}{Construction\nobreakspace 18.1.10\null }.
Then the map $(x,\lambda,q,u)\mapsto(H_u(x,\lambda,q),\lambda,q,u)$ is a PL flag homeomorphism of $\R^n\times P$ over $P$, and for every $(x,\lambda,q)\in\R^n\times\Delta^k\times\Delta^p$:
\begin{enumerate}[label=\textup{(\roman*)}]
  \item\ilb{item:escfam-clamping-path-initial} $H_0(x,\lambda,q)=x$;
  \item\ilb{item:escfam-clamping-path-terminal} for every $u\in[\tfrac12,1]$, $H_u(x,\lambda,q)=h(x,\lambda,q)$;
  \item\ilb{item:escfam-clamping-path-fix} if $h(x,\lambda,q)=x$, then for every $u\in[0,1]$, $H_u(x,\lambda,q)=x$.
\end{enumerate}
\end{lemma}
\begin{proof}[prf:escfam-clamping-path]
The product $P=\Delta^k\times\Delta^p\times[0,1]_u$ is a polyhedron, and $s\colon P\to[0,1]$ is PL.
Since $h'$ is the spatial component of the pullback of $\Phi$ along the projection $P\to\Delta^k\times\Delta^p$, it defines a PL flag homeomorphism of $\R^n\times P$ over $P$.
By \lk{section*.2231}{Lemma\nobreakspace 18.1.7\null \nobreakspace\textup{{\textup  {(i)}}\null }}, $(x,\lambda,q,u)\mapsto(H_u(x,\lambda,q),\lambda,q,u)$ is a PL flag homeomorphism of $\R^n\times P$ over $P$.
Let $(x,\lambda,q)\in\R^n\times\Delta^k\times\Delta^p$.
Since $s(\lambda,q,0)=0$ and, for every $u\in[\tfrac12,1]$, $s(\lambda,q,u)=1$, \lk{section*.2233}{Lemma\nobreakspace 18.1.7\null \nobreakspace\textup{{\textup  {(iii)}}\null }} gives~\lk{section*.2238}{\textup{{\textup  {(i)}}\null }} and~\lk{section*.2239}{\textup{{\textup  {(ii)}}\null }}.
If $h(x,\lambda,q)=x$, then for every $u\in[0,1]$, \lk{section*.2232}{Lemma\nobreakspace 18.1.7\null \nobreakspace\textup{{\textup  {(ii)}}\null }} gives $H_u(x,\lambda,q)=x$, proving~\lk{section*.2240}{\textup{{\textup  {(iii)}}\null }}.
\end{proof}

\begin{notation}[Directed base and rows]
\label{not:escfam-base}
For $k\geq0$, a parameter polytope $P$ (\lk{definition.11.2.39}{Definition\nobreakspace 11.2.39\null }), and $0\leq j\leq k$, write $B=\DSt{k}\times P$ and $S_j=\Row_j^k\times P$.
\end{notation}

\begin{lemma}[Pullbacks of open restrictions along PL flag isomorphisms are flagged-stratified]
\label{lem:escfam-flag-open-pullback}
Let $n\geq1$, let $k\geq0$ and $P$ be as in \lk{notation.18.1.12}{Notation\nobreakspace 18.1.12\null }, let $E$ be a flagged-stratified family over $B$ (\lk{definition.13.2.25}{Definition\nobreakspace 13.2.25\null }), and let $\Phi\colon\R^n\times B\to\R^n\times B$ be a PL flag isomorphism over $B$ (\lk{definition.13.2.3}{Definition\nobreakspace 13.2.3\null }) with image $\Omega=\Phi(\R^n\times B)$.
Then $\Omega$ is open in $\R^n\times B$, the partition $\widetilde E=\Phi^*(E|_\Omega)$ (\lk{definition.13.2.9}{Definition\nobreakspace 13.2.9\null }) is a flagged-stratified family over $B$, and for every $0\leq j\leq k$ and every $-1\leq d\leq n$,
\[
  \widetilde E_{S_j}^{\leq d}=\Phi^{-1}\bigl(E_{S_j}^{\leq d}\cap\Omega\bigr)
\]
(\lk{notation.13.2.14}{Notation\nobreakspace 13.2.14\null }).
\end{lemma}
\begin{proof}[prf:escfam-flag-open-pullback]
By \lk{lemma.13.2.7}{Lemma\nobreakspace 13.2.7\null }, $\Omega$ is open in $\R^n\times B$ and $\Phi\colon\R^n\times B\xrightarrow{\cong}\Omega$ is a PL homeomorphism.
By \lk{corollary.13.4.44}{Corollary\nobreakspace 13.4.44\null } and \lk{lemma.11.2.36}{Lemma\nobreakspace 11.2.36\null }, $E|_\Omega\in\PLStrat$ is a substratification of $(\R^n\times B)|_\Omega$.
For every $0\leq j\leq k$, each stratum of $(E|_\Omega)_{S_j}$ is a connected component of $A\cap\Omega$ for a stratum $A$ of $E_{S_j}$, hence an open subset of the PL manifold $A$ of the same relative spatial dimension (\lk{section*.1296}{Proposition\nobreakspace 11.2.31\null \nobreakspace\textup{{\textup  {(i)}}\null }}, \lk{definition.13.2.13}{Definition\nobreakspace 13.2.13\null }).
Consequently, for every $0\leq j\leq k$ and every $-1\leq d\leq n$, we have $(E|_\Omega)_{S_j}^{\leq d}=E_{S_j}^{\leq d}\cap\Omega$.

Let $0\leq j\leq k$ and let $e\in\Omega\cap(\R^n\times S_j)$.
Let $\varphi\colon V\times\Cone(L)\xrightarrow{\cong}W$ be a row chart of $E_{S_j}$ at $e$ of spatial dimension $a$ (\lk{definition.13.2.16}{Definition\nobreakspace 13.2.16\null }, \lk{corollary.13.4.44}{Corollary\nobreakspace 13.4.44\null }).
Since $L$ is compact, $\varphi^{-1}(W\cap\Omega)$ contains $V'\times\Cone_{<\varepsilon}(L)$ for a connected relatively open neighbourhood $V'\subseteq V$ of $(\last_a,\pr_{S_j})(e)$ and some $\varepsilon>0$.
Restricting $\varphi$ to $V'\times\Cone_{<\varepsilon}(L)$ and re-expanding $\Cone_{<\varepsilon}(L)\xrightarrow{\cong}\Cone(L)$ via \lk{lemma.11.2.24}{Lemma\nobreakspace 11.2.24\null }\lk{section*.1283}{\textup{{\textup  {(i)}}\null }}, \lk{section*.1284}{\textup{{\textup  {(ii)}}\null }} yields a row chart of $(E|_\Omega)_{S_j}$ at $e$ of spatial dimension $a$.
Hence $E|_\Omega$ is flagged-stratified (\lk{corollary.13.4.44}{Corollary\nobreakspace 13.4.44\null }).
By \lk{section*.1476}{Lemma\nobreakspace 13.5.4\null \nobreakspace\textup{{\textup  {(i)}}\null }}, $\Phi\colon\R^n\times B\xrightarrow{\cong}\Omega$ is flag-compatible over $B$.
By \lk{proposition.13.5.3}{Proposition\nobreakspace 13.5.3\null }, $\widetilde E=\Phi^*(E|_\Omega)$ is a flagged-stratified family over $B$ with identical rows and relative spatial dimensions.
Therefore, for every $0\leq j\leq k$ and every $-1\leq d\leq n$, we have $\widetilde E_{S_j}^{\leq d}=\Phi^{-1}((E|_\Omega)_{S_j}^{\leq d})=\Phi^{-1}(E_{S_j}^{\leq d}\cap\Omega)$.
\end{proof}

\begin{lemma}[Flag isomorphisms preserve skeleton properness]
\label{lem:escfam-suffix-conjugation}
Let $n\geq1$, let $S$ be a polyhedron (\lk{definition.11.1.6}{Definition\nobreakspace 11.1.6\null }), let $\Phi\colon\R^n\times S\to\R^n\times S$ be a PL flag isomorphism over $S$ (\lk{definition.13.2.3}{Definition\nobreakspace 13.2.3\null }) with image $U=\Phi(\R^n\times S)$, let $\Sigma\subseteq U$, and let $0\leq d\leq n-1$.
Then the map
\[
  (\last_d,\pr_S)\colon\Phi^{-1}(\Sigma)\longrightarrow\R^d\times S
\]
is proper if and only if the map
\[
  (\last_d,\pr_S)\colon\Sigma\longrightarrow(\last_d\times\id_S)(U)
\]
is proper.
\end{lemma}
\begin{proof}[prf:escfam-suffix-conjugation]
By \lk{lemma.13.2.7}{Lemma\nobreakspace 13.2.7\null }, $\Phi\colon\R^n\times S\xrightarrow{\cong}U$ is a PL homeomorphism, and for $1\leq d\leq n-1$ its suffix $\Phi^{(d)}\colon\R^d\times S\xrightarrow{\cong}(\last_d\times\id_S)(U)$ is a PL homeomorphism onto the open subset $(\last_d\times\id_S)(U)\subseteq\R^d\times S$ satisfying $(\last_d,\pr_S)\circ\Phi=\Phi^{(d)}\circ(\last_d,\pr_S)$.
For $d=0$, since $\Phi$ is over $S$, we have $(\last_0\times\id_S)(U)=\R^0\times S$ and the same identity holds with $\Phi^{(0)}=\id_{\R^0\times S}$.
This yields the commuting square
\[
  \dg{177}{179.0349pt}{32.23466pt}{28.91264pt}
\]
whose horizontal arrows are homeomorphisms.
Because preimages of compact subsets correspond under homeomorphisms, the left vertical map is proper if and only if the right vertical map is proper.
\end{proof}

\begin{lemma}[Escape families are invariant under PL flag homeomorphisms]
\label{lem:escfam-flag-automorphism-pullbacks}
Let $n\geq1$, let $k\geq0$ and $P$ be as in \lk{notation.18.1.12}{Notation\nobreakspace 18.1.12\null }, let $E\in\Past^+(\FlagR{n}\times B)$ (\lk{definition.13.6.4}{Definition\nobreakspace 13.6.4\null }), and let $\Gamma\colon\R^n\times B\xrightarrow{\cong}\R^n\times B$ be a PL flag homeomorphism over $B$ (\lk{definition.13.2.3}{Definition\nobreakspace 13.2.3\null }).
Then the partition $\Gamma^*E=\{\Gamma^{-1}(A):A\in E\}$ belongs to $\Past^+(\FlagR{n}\times B)$.
\end{lemma}
\begin{proof}[prf:escfam-flag-automorphism-pullbacks]
By \lk{definition.13.6.4}{Definition\nobreakspace 13.6.4\null }, it suffices to show that $\Gamma^*E$ is a flagged-stratified family over $B$, that its fibres are flag-compact, and that its rowwise skeleton projections are proper.

\emph{Step~1: $\Gamma^*E$ is flagged-stratified.}
By \lk{lemma.18.1.13}{Lemma\nobreakspace 18.1.13\null } applied with $\Omega=\R^n\times B$, $\Gamma^*E$ is a flagged-stratified family over $B$, and for every $0\leq j\leq k$ and every $0\leq d\leq n-1$, we have $(\Gamma^*E)_{S_j}^{\leq d}=\Gamma^{-1}(E_{S_j}^{\leq d})$ (\lk{notation.13.2.14}{Notation\nobreakspace 13.2.14\null }).

\emph{Step~2: the fibres are flag-compact.}
Let $b\in B$ and put $\Gamma_b=\pr_{\R^n}\circ\Gamma(-,b)\colon\R^n\xrightarrow{\cong}\R^n$.
By \lk{lemma.13.3.3}{Lemma\nobreakspace 13.3.3\null }\lk{section*.1381}{\textup{{\textup  {(i)}}\null }}, \lk{section*.1383}{\textup{{\textup  {(iii)}}\null }}, we have $i_b^*(\Gamma^*E)=\Gamma_b^*(i_b^*E)$.
By \lk{section*.1506}{Definition\nobreakspace 13.6.4\null \nobreakspace\textup{{\textup  {(1)}}\null }}, there exist a compact pasting diagram $Z\in\Past(\FlagR{n})$ and a PL flag homeomorphism $h$ of $\R^n$ with $\{h(\sigma):\sigma\in i_b^*E\}=Z$.
Then $h\circ\Gamma_b$ is a PL flag homeomorphism of $\R^n$ (\lk{corollary.13.2.8}{Corollary\nobreakspace 13.2.8\null }) with $\{(h\circ\Gamma_b)(\sigma):\sigma\in i_b^*(\Gamma^*E)\}=Z$.
Hence $i_b^*(\Gamma^*E)$ is flag-compact (\lk{definition.13.6.3}{Definition\nobreakspace 13.6.3\null }).

\emph{Step~3: the skeleton projections are proper.}
Fix $0\leq j\leq k$ and $0\leq d\leq n-1$.
By \lk{section*.1507}{Definition\nobreakspace 13.6.4\null \nobreakspace\textup{{\textup  {(2)}}\null }}, $(\last_d,\pr_{S_j})\colon E_{S_j}^{\leq d}\to\R^d\times S_j$ is proper.
Applying \lk{lemma.18.1.14}{Lemma\nobreakspace 18.1.14\null } to $\Gamma|_{S_j}\colon\R^n\times S_j\xrightarrow{\cong}\R^n\times S_j$ and $\Sigma=E_{S_j}^{\leq d}$ shows that $(\last_d,\pr_{S_j})\colon(\Gamma^*E)_{S_j}^{\leq d}\to\R^d\times S_j$ is proper.
Hence $\Gamma^*E\in\Past^+(\FlagR{n}\times B)$ (\lk{definition.13.6.4}{Definition\nobreakspace 13.6.4\null }).
\end{proof}

\begin{construction}[Pullbacks of row-constant restrictions]
\label{con:escfam-row-constant-pullback}
Let $n\geq1$, let $k\geq0$ and $P$ be as in \lk{notation.18.1.12}{Notation\nobreakspace 18.1.12\null }, and let $Y$ be a flagged-stratified family over $\{\bullet\}$ (\lk{definition.13.2.25}{Definition\nobreakspace 13.2.25\null }).
Let $U_0,\ldots,U_k\subseteq\R^n$ be open subsets, and put
\[
  \Omega=\bigcup_{j=0}^k(U_j\times S_j).
\]
For every continuous map $\Phi\colon\R^n\times B\to\Omega$ over $B$, let $\Phi^*(Y;\Omega)=\Phi^*((Y\times B)|_\Omega)$ be the partition of $\R^n\times B$ whose parts are, for $\sigma\in Y$ and $0\leq j\leq k$, the connected components of $\Phi^{-1}(\sigma\times S_j)$ (\lk{definition.13.2.9}{Definition\nobreakspace 13.2.9\null }).
\end{construction}

\begin{lemma}[Flag-compact pullbacks of row-constant restrictions are escape families]
\label{lem:escfam-row-constant-pullbacks}
Let $n\geq1$, let $k\geq0$ and $P$ be as in \lk{notation.18.1.12}{Notation\nobreakspace 18.1.12\null }, and let $Y$, $U_0,\ldots,U_k$, and $\Omega$ be as in \lk{construction.18.1.16}{Construction\nobreakspace 18.1.16\null }.
Let $\Phi\colon\R^n\times B\xrightarrow{\cong}\Omega$ be a PL flag isomorphism over $B$ onto $\Omega$ (\lk{definition.13.2.3}{Definition\nobreakspace 13.2.3\null }).
For every $b\in B$, write $\Phi_b=\pr_{\R^n}\circ\Phi(-,b)$, and assume that every component pullback $\Phi_b^*Y$ is flag-compact (\lk{definition.13.6.3}{Definition\nobreakspace 13.6.3\null }).
Then $\Phi^*(Y;\Omega)\in\Past^+(\FlagR{n}\times B)$, and for every $b\in B$, $i_b^*(\Phi^*(Y;\Omega))=\Phi_b^*Y$.
\end{lemma}
\begin{proof}[prf:escfam-row-constant-pullbacks]
By \lk{definition.13.6.4}{Definition\nobreakspace 13.6.4\null }, it suffices to show that $\Phi^*(Y;\Omega)$ is a flagged-stratified family over $B$, that its fibres are $i_b^*(\Phi^*(Y;\Omega))=\Phi_b^*Y$ and hence flag-compact, and that its rowwise skeleton projections are proper.

\emph{Step~1: $\Phi^*(Y;\Omega)$ is flagged-stratified.}
Since $Y\in\PLStrat$ (\lk{corollary.13.4.44}{Corollary\nobreakspace 13.4.44\null }) and $B\in\PLStrat$ (\lk{lemma.11.4.7}{Lemma\nobreakspace 11.4.7\null }, \lk{lemma.11.2.40}{Lemma\nobreakspace 11.2.40\null }), we have $Y\times B\in\PLStrat$ (\lk{proposition.11.4.3}{Proposition\nobreakspace 11.4.3\null }).
For every $0\leq j\leq k$, since $S_j$ is connected, the strata of $(Y\times B)_{S_j}$ are $\sigma\times S_j$ for $\sigma\in Y$, each of relative spatial dimension $\dim\sigma$.
For every $0\leq j\leq k$ and every $(x,b)\in\R^n\times S_j$, crossing a row chart of $Y$ at $x$ (\lk{definition.13.2.16}{Definition\nobreakspace 13.2.16\null }, \lk{corollary.13.4.44}{Corollary\nobreakspace 13.4.44\null }) with $\id_{S_j}$ yields a row chart of $(Y\times B)_{S_j}$ at $(x,b)$.
Hence $Y\times B$ is a flagged-stratified family over $B$ (\lk{corollary.13.4.44}{Corollary\nobreakspace 13.4.44\null }) with $(Y\times B)_{S_j}^{\leq d}=Y^{\leq d}\times S_j$ for every $0\leq d\leq n-1$.
By \lk{lemma.18.1.13}{Lemma\nobreakspace 18.1.13\null } applied to $Y\times B$ and $\Phi$, $\Phi^*(Y;\Omega)=\Phi^*((Y\times B)|_\Omega)$ is a flagged-stratified family over $B$, and for every $0\leq j\leq k$ and every $0\leq d\leq n-1$, we have
\[
  \bigl(\Phi^*(Y;\Omega)\bigr)_{S_j}^{\leq d}=\Phi^{-1}\bigl((Y^{\leq d}\times S_j)\cap\Omega\bigr)=\Phi^{-1}\bigl((Y|_{U_j})^{\leq d}\times S_j\bigr),
\]
where $(Y|_{U_j})^{\leq d}=Y^{\leq d}\cap U_j$ because every stratum of $Y|_{U_j}$ is a connected component of $\sigma\cap U_j$ for some $\sigma\in Y$, hence an open subset of the PL manifold $\sigma$ of dimension $\dim\sigma$ (\lk{section*.1296}{Proposition\nobreakspace 11.2.31\null \nobreakspace\textup{{\textup  {(i)}}\null }}).

\emph{Step~2: the fibres are flag-compact.}
For every $0\leq j\leq k$ and every $b\in S_j$, the slice $\Phi_b\colon\R^n\xrightarrow{\cong}U_j$ is a PL homeomorphism (\lk{lemma.13.2.7}{Lemma\nobreakspace 13.2.7\null }), so \lk{section*.1381}{Lemma\nobreakspace 13.3.3\null \nobreakspace\textup{{\textup  {(i)}}\null }} gives $i_b^*(\Phi^*(Y;\Omega))=\Phi_b^*Y$, which is flag-compact by hypothesis.

\emph{Step~3: the skeleton projections are proper.}
Fix $0\leq j\leq k$, pick $b\in S_j$, and fix $0\leq d\leq n-1$.
By \lk{definition.13.6.3}{Definition\nobreakspace 13.6.3\null }, choose a compact pasting diagram $Z\in\Past(\FlagR{n})$ and a PL flag homeomorphism $h\colon\R^n\xrightarrow{\cong}\R^n$ with $\{h(\sigma):\sigma\in\Phi_b^*Y\}=Z$, so that $\Phi_b^*Y=h^*Z$.
By \lk{theorem.13.10.4}{Theorem\nobreakspace 13.10.4\null } and \lk{section*.1507}{Definition\nobreakspace 13.6.4\null \nobreakspace\textup{{\textup  {(2)}}\null }}, $\last_d\colon Z^{\leq d}\to\R^d$ is proper.
By \lk{lemma.18.1.13}{Lemma\nobreakspace 18.1.13\null } applied to $Z$ with $h$ and to $Y$ with $\Phi_b\colon\R^n\xrightarrow{\cong}U_j$, we have
\[
  h^{-1}(Z^{\leq d})=(\Phi_b^*Y)^{\leq d}=\Phi_b^{-1}\bigl((Y|_{U_j})^{\leq d}\bigr).
\]
Applying \lk{lemma.18.1.14}{Lemma\nobreakspace 18.1.14\null } over $\{\bullet\}$ first to $h$ and $Z^{\leq d}$, then to $\Phi_b$ and $(Y|_{U_j})^{\leq d}$, shows that $\last_d\colon(\Phi_b^*Y)^{\leq d}\to\R^d$ is proper and therefore $\last_d\colon(Y|_{U_j})^{\leq d}\to\last_d(U_j)$ is proper.
Crossing with $\id_{S_j}$ shows that the product map
\[
  \last_d\times\id_{S_j}\colon(Y|_{U_j})^{\leq d}\times S_j\longrightarrow\last_d(U_j)\times S_j
\]
is proper.
Applying \lk{lemma.18.1.14}{Lemma\nobreakspace 18.1.14\null } to $\Phi|_{S_j}\colon\R^n\times S_j\xrightarrow{\cong}U_j\times S_j$ and $\Sigma=(Y|_{U_j})^{\leq d}\times S_j$ shows that $(\last_d,\pr_{S_j})\colon(\Phi^*(Y;\Omega))_{S_j}^{\leq d}\to\R^d\times S_j$ is proper.
Thus $\Phi^*(Y;\Omega)\in\Past^+(\FlagR{n}\times B)$ by \lk{definition.13.6.4}{Definition\nobreakspace 13.6.4\null }.
\end{proof}

\begin{proposition}[{Skeleton properness of $\Phi^*(E|_\Omega)$ is a closedness condition}]
\label{prop:escfam-flag-open-skeleta}
Let $n\geq1$, let $k\geq0$ and $P$ be as in \lk{notation.18.1.12}{Notation\nobreakspace 18.1.12\null }, let $E\in\Past^+(\FlagR{n}\times B)$ (\lk{definition.13.6.4}{Definition\nobreakspace 13.6.4\null }), let $\Phi\colon\R^n\times B\xrightarrow{\cong}\Omega\subseteq\R^n\times B$ be a PL flag isomorphism over $B$ onto an open subset $\Omega$, and put $\widetilde E=\Phi^*(E|_\Omega)$ (\lk{lemma.18.1.13}{Lemma\nobreakspace 18.1.13\null }).
Fix $0\leq j\leq k$ and $0\leq d\leq n-1$, and put
\[
  \Sigma=E_{S_j}^{\leq d},
  \qquad
  p_d=(\last_d,\pr_{S_j})\colon\R^n\times S_j\longrightarrow\R^d\times S_j,
  \qquad
  V=p_d\bigl(\Omega\cap(\R^n\times S_j)\bigr)
\]
(\lk{notation.13.2.14}{Notation\nobreakspace 13.2.14\null }).
Then:
\begin{enumerate}[label=\textup{(\roman*)}]
  \item\ilb{item:escfam-flag-open-skeleta-criterion} The map $(\last_d,\pr_{S_j})\colon\widetilde E_{S_j}^{\leq d}\to\R^d\times S_j$ is proper if and only if $\Sigma\cap\Omega$ is closed in $\Sigma\cap p_d^{-1}(V)$.
  \item\ilb{item:escfam-flag-open-skeleta-inclusion} If $\Sigma\cap p_d^{-1}(V)\subseteq\Omega$, then $(\last_d,\pr_{S_j})\colon\widetilde E_{S_j}^{\leq d}\to\R^d\times S_j$ is proper.
\end{enumerate}
\end{proposition}
\begin{proof}[prf:escfam-flag-open-skeleta]
\emph{Assertion~\lk{section*.2246}{\textup{{\textup  {(i)}}\null }}.}
By \lk{lemma.18.1.13}{Lemma\nobreakspace 18.1.13\null }, we have $\widetilde E_{S_j}^{\leq d}=\Phi^{-1}(\Sigma\cap\Omega)$.
By \lk{lemma.18.1.14}{Lemma\nobreakspace 18.1.14\null } applied to $\Phi|_{S_j}\colon\R^n\times S_j\xrightarrow{\cong}\Omega\cap(\R^n\times S_j)$ and $\Sigma\cap\Omega$, the map $(\last_d,\pr_{S_j})\colon\widetilde E_{S_j}^{\leq d}\to\R^d\times S_j$ is proper if and only if $p_d|_{\Sigma\cap\Omega}\colon\Sigma\cap\Omega\to V$ is proper.
Since $p_d|_\Sigma\colon\Sigma\to\R^d\times S_j$ is proper (\lk{section*.1507}{Definition\nobreakspace 13.6.4\null \nobreakspace\textup{{\textup  {(2)}}\null }}), its restriction
\[
  p_d|_{\Sigma\cap p_d^{-1}(V)}\colon\Sigma\cap p_d^{-1}(V)\longrightarrow V
\]
is proper: every compact subset $C\subseteq V$ has preimage $p_d^{-1}(C)\cap\Sigma$ contained in $\Sigma\cap p_d^{-1}(V)$ and compact.
By \lk{lemma.13.2.7}{Lemma\nobreakspace 13.2.7\null }, $V$ is open in $\R^d\times S_j$ (and equals $\R^0\times S_j$ when $d=0$).
Because $\Sigma$ is closed in $\R^n\times S_j$ (\lk{lemma.13.4.46}{Lemma\nobreakspace 13.4.46\null }), the open subset $\Sigma\cap p_d^{-1}(V)$ of $\Sigma$ and the open subset $V$ of $\R^d\times S_j$ are locally compact Hausdorff spaces, and $\Sigma\cap\Omega$ is open in $\Sigma\cap p_d^{-1}(V)$.
If $\Sigma\cap\Omega$ is closed in $\Sigma\cap p_d^{-1}(V)$, its intersection with each compact preimage is compact.
Conversely, suppose $p_d|_{\Sigma\cap\Omega}$ is proper.
Let $z$ be in the closure of $\Sigma\cap\Omega$ in $\Sigma\cap p_d^{-1}(V)$.
Choose a compact neighbourhood $K$ of $z$ in $\Sigma\cap p_d^{-1}(V)$.
The inverse image of the compact set $p_d(K)$ under $p_d|_{\Sigma\cap\Omega}$ is compact, so its closed subset $K\cap\Omega$ is compact.
Thus $K\cap\Omega$ is closed in $\Sigma\cap p_d^{-1}(V)$.
Since $z$ belongs to its closure, $z\in\Omega$.

\emph{Assertion~\lk{section*.2247}{\textup{{\textup  {(ii)}}\null }}.}
If $\Sigma\cap p_d^{-1}(V)\subseteq\Omega$, then $\Sigma\cap\Omega=\Sigma\cap p_d^{-1}(V)$, which is closed in itself; hence~\lk{section*.2246}{\textup{{\textup  {(i)}}\null }} applies.
\end{proof}

\begin{lemma}[Skeleta of fibres are fibres of skeleta]
\label{lem:escfam-fibre-skeleta}
Let $n,k\geq0$ and $P$ be as in \lk{notation.18.1.12}{Notation\nobreakspace 18.1.12\null }, let $F$ be a flagged-stratified family over $B$ (\lk{definition.13.2.25}{Definition\nobreakspace 13.2.25\null }), let $b\in B$, and let $-1\leq d\leq n$.
Then (\lk{notation.13.2.14}{Notation\nobreakspace 13.2.14\null })
\[
  F^{\leq d}\cap(\R^n\times\{b\})=(i_b^*F)^{\leq d}\times\{b\}.
\]
\end{lemma}
\begin{proof}[prf:escfam-fibre-skeleta]
For $n=0$, both sides equal $\R^0\times\{b\}$ if $d\geq0$ and $\varnothing$ if $d<0$ (\lk{notation.13.2.14}{Notation\nobreakspace 13.2.14\null }).
Assume $n\geq1$, and let $S_j$ be the row of $B$ containing $b$.
Since the rows of $B$ are pairwise disjoint, $F^{\leq d}\cap(\R^n\times\{b\})=F_{S_j}^{\leq d}\cap(\R^n\times\{b\})$.
By \lk{definition.13.2.9}{Definition\nobreakspace 13.2.9\null } and \lk{section*.1550}{Theorem\nobreakspace 13.9.1\null \nobreakspace\textup{{\textup  {(i)}}\null }}, $i_b^*F$ is a flagged-stratified partition of $\FlagR{n}$ whose strata are the projections to $\R^n$ of the connected components of the nonempty intersections $A\cap(\R^n\times\{b\})$ as $A$ ranges over the strata of $F_{S_j}$.
By \lk{lemma.13.4.47}{Lemma\nobreakspace 13.4.47\null }, every connected component of $A\cap(\R^n\times\{b\})$ has dimension equal to the relative spatial dimension of $A$.
Hence, for every $x\in\R^n$, we have $(x,b)\in F_{S_j}^{\leq d}$ if and only if $x\in(i_b^*F)^{\leq d}$.
\end{proof}

\needspace{7\baselineskip}
\begin{lemma}[Restriction to a single-row polytope]
\label{lem:escfam-row-polytope-restriction}
Let $n,k\geq0$ and $P$ be as in \lk{notation.18.1.12}{Notation\nobreakspace 18.1.12\null }, let $E$ be a flagged-stratified family over $B$ (\lk{definition.13.2.25}{Definition\nobreakspace 13.2.25\null }), let $0\leq j\leq k$, and let $K\subseteq S_j$ be a parameter polytope (\lk{definition.11.2.39}{Definition\nobreakspace 11.2.39\null }).
Then the component-refined restriction $E|_K=\iota^*E$ along the inclusion $\iota\colon\DSt{0}\times K\to B$ is a flagged-stratified family over $K$, and for every $-1\leq d\leq n$,
\[
  (E|_K)^{\leq d}=E_{S_j}^{\leq d}\cap(\R^n\times K)
\]
(\lk{notation.13.2.14}{Notation\nobreakspace 13.2.14\null }).
Moreover, if $E\in\Past^+(\FlagR{n}\times B)$, then $E|_K\in\Past^+(\FlagR{n}\times K)$.
\end{lemma}
\begin{proof}[prf:escfam-row-polytope-restriction]
The inclusion $\iota\colon\DSt{0}\times K\to B$ maps the single stratum of $\DSt{0}\times K$ into $S_j$.
By \lk{section*.1550}{Theorem\nobreakspace 13.9.1\null \nobreakspace\textup{{\textup  {(i)}}\null }}, $E|_K=\iota^*E$ is a flagged-stratified family over $K$, and if $E\in\Past^+(\FlagR{n}\times B)$ then $E|_K\in\Past^+(\FlagR{n}\times K)$ by \lk{section*.1552}{Theorem\nobreakspace 13.9.1\null \nobreakspace\textup{{\textup  {(iii)}}\null }}.
Let $-1\leq d\leq n$ and let $b\in K$.
By \lk{section*.1381}{Lemma\nobreakspace 13.3.3\null \nobreakspace\textup{{\textup  {(i)}}\null }}, $i_b^*(E|_K)=i_b^*E$.
Applying \lk{lemma.18.1.19}{Lemma\nobreakspace 18.1.19\null } to $E|_K$ and to $E$ at $b$ gives
\[
  (E|_K)^{\leq d}\cap(\R^n\times\{b\})
  =\bigl(i_b^*(E|_K)\bigr)^{\leq d}\times\{b\}
  =(i_b^*E)^{\leq d}\times\{b\}
  =E_{S_j}^{\leq d}\cap(\R^n\times\{b\}).
\]
Taking the union over $b\in K$ yields $(E|_K)^{\leq d}=E_{S_j}^{\leq d}\cap(\R^n\times K)$.
\end{proof}

\section{Rowwise properness and row products}\label{sec:escfam-properness-clamping}

The main result of this section, \lk{theorem.18.2.5}{Theorem\nobreakspace 18.2.5\null }, characterizes escape families by products over rows.
\lk{theorem.18.2.6}{Theorem\nobreakspace 18.2.6\null } splits every escape family globally over its parameter polytope.
\lk{lemma.18.2.1}{Lemma\nobreakspace 18.2.1\null } constructs such products from properness, and \lk{lemma.18.2.3}{Lemma\nobreakspace 18.2.3\null } proves the converse.

\begin{lemma}[Global products over a polytope from stratumwise properness]
\label{lem:escfam-staircase-exhaustion}
Let $n\geq1$ and $k\geq0$, let $X$ be a nonempty compact polyhedron (\lk{definition.11.1.6}{Definition\nobreakspace 11.1.6\null }) equipped with PL functions $1\equiv f_0\geq f_1\geq\cdots\geq f_k\geq f_{k+1}\equiv0$ from $X$ to $[0,1]$, and let $Q$ be a nonempty compact convex polytope with basepoint $q_0\in Q$.
Let $\mathcal L$ be a partition of $\R^n\times X\times Q$ such that only finitely many parts meet each compact subpolyhedron and each intersection is locally closed and locally polyhedral, and let $\varnothing=\Sigma_{-1}\subseteq\Sigma_0\subseteq\cdots\subseteq\Sigma_{n-1}\subseteq\R^n\times X\times Q$ be closed subsets.
For every $0\leq j\leq k$ and every $\varepsilon>0$, put
\[
  K_j^{\mathrm{row}}(\varepsilon)=\bigl\{z\in X:f_j(z)\geq\varepsilon\text{ and }f_{j+1}(z)=0\bigr\}.
\]
Assume:
\begin{enumerate}[label=\textup{(\arabic*)}]
  \item\ilb{item:escfam-staircase-exhaustion-stratumwise-properness} for every $0\leq j\leq k$, every $\varepsilon>0$, and every $0\leq d\leq n-1$, the map
  \[
    (\last_d,\pr_X,\pr_Q)\colon\Sigma_d\cap\bigl(\R^n\times K_j^{\mathrm{row}}(\varepsilon)\times Q\bigr)
    \longrightarrow\R^d\times K_j^{\mathrm{row}}(\varepsilon)\times Q
  \]
  is proper;
  \item\ilb{item:escfam-staircase-exhaustion-coordinate-flag-local-products} for every point $w=(x_0,z_0,q'_0)\in\R^n\times X\times Q$, let $a(w)\in\{0,\ldots,n\}$ be the largest integer with $w\notin\Sigma_{a(w)-1}$; then $(\pr_Q,\last_{a(w)}\circ\pr_{\R^n})\colon\R^n\times X\times Q\to Q\times\R^{a(w)}$ has a chart near $w$ preserving $\pr_X$ and $\mathcal L$ in the sense of \lk{definition.12.1.1}{Definition\nobreakspace 12.1.1\null }.
\end{enumerate}
Here and in the applications of this lemma, we identify $\R^n\times X\times\{q_0\}$ with $\R^n\times X$ by projection.
Then there exists a global PL homeomorphism $G\colon(\R^n\times X)\times Q\xrightarrow{\cong}\R^n\times X\times Q$ over $X\times Q$ such that, for every $(x,z)\in\R^n\times X$, $G(x,z,q_0)=(x,z,q_0)$, and, for every $L\in\mathcal L$,
\[
  G\Bigl(\bigl(L\cap(\R^n\times X\times\{q_0\})\bigr)\times Q\Bigr)=L.
\]
\end{lemma}
\begin{proof}[prf:escfam-staircase-exhaustion]
We construct an exhaustion $K_1\subset K_2\subset\cdots$ of $\R^n\times X$ by compact subpolyhedra such that $\pr_Q\colon K_\nu\times Q\to Q$ has local products preserving $\pr_X$ and $\mathcal L$ (Steps~1 and~2), and glue products $G_\nu$ of these maps into $G$ (Step~3).

\emph{Step~1: an exhaustion by unions of boxes whose facets in direction $i$ avoid $\Sigma_{n-i}$ over $\{f_j\geq\varepsilon_j^{(\nu)},\,f_{j+1}\leq\varepsilon_{j+1}^{(\nu)}\}$.}
We construct an exhaustion $K_1\subset\operatorname{int}_{\R^n\times X}(K_2)\subset K_2\subset\cdots$ of $\R^n\times X$ by compact subpolyhedra
\[
  K_\nu=\bigcup_{j=0}^k\Bigl(C_j^{(\nu)}\times\bigl\{z\in X:f_j(z)\geq\varepsilon_j^{(\nu)}\bigr\}\Bigr),
  \qquad
  C_j^{(\nu)}=\prod_{i=1}^n\bigl[-R_{j,i}^{(\nu)},R_{j,i}^{(\nu)}\bigr],
\]
with $1=\varepsilon_0^{(\nu)}>\varepsilon_1^{(\nu)}>\cdots>\varepsilon_k^{(\nu)}>0$, $\varepsilon_{k+1}^{(\nu)}=0$, $R_{j,i}^{(\nu)}\geq\nu$, and $C_0^{(\nu)}\boxin C_1^{(\nu)}\boxin\cdots\boxin C_k^{(\nu)}\boxin C_0^{(\nu+1)}$.
For $1\leq i\leq n$, set $R_{k,i}^{(0)}=0$.
Given step $\nu-1$, construct step $\nu\geq1$ for $j=0,1,\ldots,k$ in turn:
\begin{enumerate}[label=\textup{(\arabic*)}]
  \item With $\varepsilon_j^{(\nu)}>0$ fixed (taking $\varepsilon_0^{(\nu)}=1$), set $M_i^{\mathrm{prev}}=R_{k,i}^{(\nu-1)}$ if $j=0$ and $M_i^{\mathrm{prev}}=R_{j-1,i}^{(\nu)}$ if $j\geq1$, for every $1\leq i\leq n$.
  Choose $R_{j,n}^{(\nu)},\ldots,R_{j,1}^{(\nu)}$ in descending order.
  Once $R_{j,n}^{(\nu)},\ldots,R_{j,i+1}^{(\nu)}$ are fixed, put
  \[
    D_{>i}=\prod_{h=i+1}^n\bigl[-R_{j,h}^{(\nu)},R_{j,h}^{(\nu)}\bigr].
  \]
  By~\lk{section*.2251}{\textup{{\textup  {(1)}}\null }} at $d=n-i$, the set
  \[
    \Sigma_{n-i}\cap
    \bigl(\R^i\times D_{>i}\times
      K_j^{\mathrm{row}}(\varepsilon_j^{(\nu)})\times Q\bigr)
  \]
  is compact.
  Choose $R_{j,i}^{(\nu)}>\max\{\nu,M_i^{\mathrm{prev}}\}+1$ such that $\abs{x_i}<R_{j,i}^{(\nu)}$ for every point $(x,z,q)$ of this set.
  For every $1\leq i\leq n$, the union of two opposite facets
  \[
    W_{j,i}^{(\nu)}
    =\bigl\{x\in C_j^{(\nu)}:\abs{x_i}=R_{j,i}^{(\nu)}\bigr\}
  \]
  therefore satisfies
  \[
    \bigl(W_{j,i}^{(\nu)}\times
      K_j^{\mathrm{row}}(\varepsilon_j^{(\nu)})\times Q\bigr)
      \cap\Sigma_{n-i}=\varnothing.
  \]
  \item If $j<k$, for every $1\leq i\leq n$, put
  \[
    T_{j,i}
    =\bigl(W_{j,i}^{(\nu)}\times
      \{z\in X:f_j(z)\geq\varepsilon_j^{(\nu)}\}\times Q\bigr)
      \cap\Sigma_{n-i}.
  \]
  Each $T_{j,i}$ is compact, and by item~\textup{(1)}, every $(x,z,q)\in T_{j,i}$ satisfies $f_{j+1}(z)>0$.
  Choose $\varepsilon_{j+1}^{(\nu)}$ such that $0<\varepsilon_{j+1}^{(\nu)}<\min\{\varepsilon_j^{(\nu)},2^{-\nu}\}$ and, for every $1\leq i\leq n$ with $T_{j,i}\neq\varnothing$,
  \[
    \varepsilon_{j+1}^{(\nu)}<\min_{T_{j,i}}f_{j+1}.
  \]
  Then for every $1\leq i\leq n$,
  \begin{equations*}[rL]
      \Bigl(W_{j,i}^{(\nu)}\times
        \bigl\{z\in X:
          &f_j(z)\geq\varepsilon_j^{(\nu)},\\
          &f_{j+1}(z)\leq\varepsilon_{j+1}^{(\nu)}\bigr\}
        \times Q\Bigr)\cap\Sigma_{n-i}
      =\varnothing.
    \end{equations*}
\end{enumerate}
Since $C_k^{(\nu)}\boxin C_0^{(\nu+1)}$ and $f_0\equiv1$, we have
\begin{equations*}[rL]
    K_\nu
      &\subseteq C_k^{(\nu)}\times X
       \subset\operatorname{int}(C_0^{(\nu+1)})\times X\\
      &\subseteq\operatorname{int}_{\R^n\times X}(K_{\nu+1}),
    \qquad
    \bigcup_{\nu\geq1}K_\nu=\R^n\times X.
  \end{equations*}

\emph{Step~2: $\pr_Q\colon K_\nu\times Q\to Q$ has local products preserving $\pr_X$ and $\mathcal L$.}
Fix $\nu\geq1$ and $w_0=(x_0,z_0,q'_0)\in K_\nu\times Q$, and put $a=a(w_0)\in\{0,\ldots,n\}$ as in~\lk{section*.2252}{\textup{{\textup  {(2)}}\null }}.
Because $C_0^{(\nu)}\boxin\cdots\boxin C_k^{(\nu)}$ have pairwise disjoint boundaries, $x_0\in\partial C_r^{(\nu)}$ holds for at most one $r\in\{0,\ldots,k\}$.
Choose an open box $U_x\subseteq\R^n$ containing $x_0$ and an open neighbourhood $U_z\subseteq X$ of $z_0$ so small that, for every $0\leq s\leq k$:
\begin{enumerate}[label=\textup{(\arabic*)}]
  \item if $x_0\notin C_s^{(\nu)}$, then $(C_s^{(\nu)}\times\{f_s\geq\varepsilon_s^{(\nu)}\})\cap(U_x\times U_z)=\varnothing$;
  \item if $x_0\in\operatorname{int}(C_s^{(\nu)})$, then $(C_s^{(\nu)}\times\{f_s\geq\varepsilon_s^{(\nu)}\})\cap(U_x\times U_z)=U_x\times(\{f_s\geq\varepsilon_s^{(\nu)}\}\cap U_z)$;
  \item if $f_s(z_0)<\varepsilon_s^{(\nu)}$, then $f_s(z)<\varepsilon_s^{(\nu)}$ for every $z\in U_z$, and if $f_s(z_0)>\varepsilon_s^{(\nu)}$, then $f_s(z)>\varepsilon_s^{(\nu)}$ for every $z\in U_z$;
  \item if $x_0\in\partial C_s^{(\nu)}$ and $1\leq i\leq n$ satisfies $\abs{x_{0,i}}<R_{s,i}^{(\nu)}$, then $\abs{x_i}<R_{s,i}^{(\nu)}$ for every $x\in U_x$.
\end{enumerate}
If $x_0\in\partial C_r^{(\nu)}$, then one of the following holds:
\begin{enumerate}[label=\textup{(\arabic*)}]
  \item $f_r(z_0)<\varepsilon_r^{(\nu)}$, so the $r$-th member $C_r^{(\nu)}\times\{f_r\geq\varepsilon_r^{(\nu)}\}$ is disjoint from $U_x\times U_z$;
  \item $f_s(z_0)>\varepsilon_s^{(\nu)}$ for some $s>r$, so $x_0\in\operatorname{int}(C_s^{(\nu)})$ gives $U_x\times U_z\subseteq K_\nu$;
  \item $f_r(z_0)\geq\varepsilon_r^{(\nu)}$ and $f_{r+1}(z_0)\leq\varepsilon_{r+1}^{(\nu)}$, where $f_{k+1}=0$ when $r=k$.
\end{enumerate}
In case~\textup{(3)}, let $1\leq i\leq n$ satisfy $\abs{x_{0,i}}=R_{r,i}^{(\nu)}$.
Then $x_0\in W_{r,i}^{(\nu)}$.
By Step~1, $(x_0,z_0,q'_0)\notin\Sigma_{n-i}$.
Hence $a\geq n-i+1$, and $x_i$ is a coordinate of $\last_a x$.
By item~\textup{(4)}, every coordinate $1\leq i\leq n$ with $\abs{x_{0,i}}<R_{r,i}^{(\nu)}$ satisfies $\abs{x_i}<R_{r,i}^{(\nu)}$ for every $x\in U_x$.
In every case, there is a closed subpolyhedron $T\subseteq\R^a\times X$ such that
\[
  K_\nu\cap(U_x\times U_z)=\bigl\{(x,z)\in U_x\times U_z:(\last_a x,z)\in T\bigr\}.
\]

Let $\phi\colon F\times V\xrightarrow{\cong}O$ be a chart at $w_0$ from~\lk{section*.2252}{\textup{{\textup  {(2)}}\null }} over a relatively open $V\subseteq Q\times\R^a$ with $\pr_X\circ\phi(y,v)=u(y)$.
Shrink $F\times V$ to $F'\times(J\times W_x)\subseteq\phi^{-1}(U_x\times U_z\times Q)$ with $F'\subseteq F$ open polyhedral, $J\subseteq Q$ relatively open, and $W_x\subseteq\R^a$ open.
Put $\widetilde V=\{(y,w)\in F'\times W_x:(w,u(y))\in T\}$, a closed subpolyhedron of $F'\times W_x$ (\lk{definition.11.1.16}{Definition\nobreakspace 11.1.16\null }, \lk{definition.11.1.22}{Definition\nobreakspace 11.1.22\null }, \lk{lemma.11.1.23}{Lemma\nobreakspace 11.1.23\null }, \lk{lemma.11.1.24}{Lemma\nobreakspace 11.1.24\null }).
Then the map
\[
  \psi\colon\widetilde V\times J\longrightarrow K_\nu\times Q,
  \qquad
  \psi\bigl((y,w),q\bigr)=\phi\bigl(y,(q,w)\bigr),
\]
is a chart of $\pr_Q\colon K_\nu\times Q\to Q$ over $J$ preserving $\pr_X$ and the finitely many parts of $\mathcal L$ meeting $K_\nu\times Q$ (\lk{definition.12.1.1}{Definition\nobreakspace 12.1.1\null }).

Put $B_\nu=\operatorname{int}_{\R^n\times X}(K_\nu)$.
On $U_x\times U_z$, the coordinate projection $(x,z)\mapsto(\last_a x,z)$ is open onto $\last_a(U_x)\times U_z$.
Therefore $B_\nu\cap(U_x\times U_z)$ is the preimage of the relative interior of $T\cap(\last_a(U_x)\times U_z)$ in $\last_a(U_x)\times U_z$.
Because $\psi$ preserves $(\last_a x,z)$, it also preserves the subset $B_\nu\times Q$ (\lk{definition.12.1.1}{Definition\nobreakspace 12.1.1\null }).

\emph{Step~3: the products $G_\nu$ glue to $G$.}
For every $\nu\geq1$, we inductively construct a normalized product $G_\nu\colon K_\nu\times Q\xrightarrow{\cong}K_\nu\times Q$ of $\pr_Q\colon K_\nu\times Q\to Q$ at $q_0$ preserving $\pr_X$, $\mathcal L$, and $B_\nu\times Q$ (\lk{definition.12.1.2}{Definition\nobreakspace 12.1.2\null }).
The compact convex polytope $Q$ is PL contractible to $q_0$ (\lk{lemma.12.1.5}{Lemma\nobreakspace 12.1.5\null }, \lk{definition.12.1.11}{Definition\nobreakspace 12.1.11\null }).
For $\nu=1$, applying \lk{theorem.12.1.12}{Theorem\nobreakspace 12.1.12\null } to $\pr_Q\colon K_1\times Q\to Q$ at $q_0$ yields $G_1$.
Put $K_0=\varnothing$.
Given $G_\nu$, the subset $B_\nu=\operatorname{int}_{K_{\nu+1}}(K_\nu)$ is an open subpolyhedron of $K_{\nu+1}$ (\lk{lemma.11.1.15}{Lemma\nobreakspace 11.1.15\null }, \lk{definition.11.1.16}{Definition\nobreakspace 11.1.16\null }).
Since $K_{\nu-1}\times Q\subset B_\nu\times Q$, the preimage $G_\nu^{-1}(K_{\nu-1}\times Q)$ is a closed subpolyhedron of $K_\nu\times Q$ (\lk{section*.1247}{Lemma\nobreakspace 11.1.17\null \nobreakspace\textup{{\textup  {(i)}}\null }}, \lk{lemma.11.1.24}{Lemma\nobreakspace 11.1.24\null }), so its projection to $K_\nu$ is a compact polyhedron (\lk{proposition.A.11.4}{Proposition\nobreakspace A.11.4\null }); hence the prescribed locus
\[
  A_\nu
    =K_{\nu-1}\cup
      \pr_{\R^n\times X}\bigl(G_\nu^{-1}(K_{\nu-1}\times Q)\bigr)
    \subset B_\nu
\]
is a compact subpolyhedron of $K_\nu$ (\lk{proposition.A.11.1}{Proposition\nobreakspace A.11.1\null }, \lk{proposition.A.11.4}{Proposition\nobreakspace A.11.4\null }) and therefore a compact subpolyhedron of $B_\nu$ (\lk{definition.11.1.16}{Definition\nobreakspace 11.1.16\null }, \lk{lemma.11.1.24}{Lemma\nobreakspace 11.1.24\null }).
Because $B_\nu\subseteq B_{\nu+1}$, the product $G_\nu|_{B_\nu\times Q}$ preserves the subset $B_{\nu+1}\times Q$.
Applying \lk{theorem.12.1.12}{Theorem\nobreakspace 12.1.12\null } to $\pr_Q\colon K_{\nu+1}\times Q\to Q$ at $q_0$ with prescribed product $\Theta_\nu=G_\nu|_{B_\nu\times Q}$ around $A_\nu\subset B_\nu$ (\lk{definition.12.1.3}{Definition\nobreakspace 12.1.3\null }) yields $G_{\nu+1}\colon K_{\nu+1}\times Q\xrightarrow{\cong}K_{\nu+1}\times Q$ agreeing with $G_\nu$ on $A_\nu\times Q$.
The stabilization inclusions are
\[
  K_{\nu-1}\subseteq A_\nu\subset K_\nu\subseteq A_{\nu+1},
  \qquad
  G_\nu^{-1}(K_{\nu-1}\times Q)\subseteq A_\nu\times Q.
\]
Thus every $G_\mu$ with $\mu\geq\nu$ agrees with $G_\nu$ on $K_{\nu-1}\times Q$ and on $G_\nu^{-1}(K_{\nu-1}\times Q)$.
They define a bijection
\[
  G\colon(\R^n\times X)\times Q\longrightarrow\R^n\times X\times Q
\]
over $X\times Q$ with $G(x,z,q_0)=(x,z,q_0)$ for every $(x,z)\in\R^n\times X$.
For every $\nu\geq2$, the map and its inverse satisfy
\[
  G|_{K_{\nu-1}\times Q}=G_\nu|_{K_{\nu-1}\times Q},
  \qquad
  G^{-1}|_{K_{\nu-1}\times Q}=G_\nu^{-1}|_{K_{\nu-1}\times Q}.
\]
The open sets
\[
  \bigl\{\operatorname{int}_{\R^n\times X}(K_{\nu-1})\times Q\bigr\}_{\nu\geq2}
\]
cover $\R^n\times X\times Q$, and on each of them the induced PL structures from $K_\nu\times Q$ and from $\R^n\times X\times Q$ coincide (\lk{lemma.11.1.19}{Lemma\nobreakspace 11.1.19\null }).
Hence $G$ is a homeomorphism and is globally PL (\lk{section*.1265}{Lemma\nobreakspace 11.1.38\null \nobreakspace\textup{{\textup  {(i)}}\null }}), with PL inverse $G^{-1}$ (\lk{section*.1247}{Lemma\nobreakspace 11.1.17\null \nobreakspace\textup{{\textup  {(i)}}\null }}).
For every $L\in\mathcal L$, we have $G\bigl((L\cap(\R^n\times X\times\{q_0\}))\times Q\bigr)=L$.
\end{proof}

\begin{lemma}[Products on the ends of a coordinate]
\label{lem:escfam-end-products}
Let $2\leq j\leq n$, and let $F$ be a flagged-stratified family on $\R^n$ over $\{\bullet\}$ (\lk{definition.13.2.25}{Definition\nobreakspace 13.2.25\null }) such that $\last_d\colon F^{\leq d}\to\R^d$ is proper for every $0\leq d\leq n-1$ (\lk{notation.13.2.14}{Notation\nobreakspace 13.2.14\null }).
Let $D\subseteq\R^{n-j}$ be a compact box, let $M>0$ and $\epsilon\in\{-1,1\}$, put $c=\epsilon M$, and suppose that the end
\[
  W=\bigl\{(v,t,z)\in\R^{j-1}\times\R\times D:\epsilon t\geq M\bigr\}
\]
satisfies $F^{\leq n-j}\cap W=\varnothing$.
Then there is a PL homeomorphism $\Psi\colon W\xrightarrow{\cong}W$ preserving the coordinates $(t,z)$ such that, for every $(v,t,z)\in W$ and every $A\in F$, $\Psi(v,c,z)=(v,c,z)$ and
\[
  \Psi(v,t,z)\in A
  \quad\Longleftrightarrow\quad
  (v,c,z)\in A.
\]
\end{lemma}
\begin{proof}[prf:escfam-end-products]
For every integer $m\geq0$, put $c_m=\epsilon(M+m)$, let $J_m$ be the closed interval with endpoints $c_m$ and $c_{m+1}$, and put $W_m=\R^{j-1}\times J_m\times D$.

\emph{Step~1: a PL homeomorphism $G_m$ of $W_m$ over $J_m\times D$, equal to the identity at $t=c_m$, with $G_m(v,t,z)\in A$ if and only if $(v,c_m,z)\in A$ for every $A\in F$.}
After interchanging the last two factors of $W_m$, we apply \lk{lemma.18.2.1}{Lemma\nobreakspace 18.2.1\null } in spatial dimension $j-1$ with $k=0$, $X=D$, $f_0\equiv1$, $f_1\equiv0$, $Q=J_m$, $q_0=c_m$, the partition
\[
  \mathcal L=\{A\cap W_m:A\in F,\ A\cap W_m\neq\varnothing\},
\]
and the closed sets $\Sigma_{-1}=\varnothing$ and $\Sigma_r=F^{\leq n-j+1+r}\cap W_m$ for $0\leq r\leq j-2$ (\lk{lemma.13.4.46}{Lemma\nobreakspace 13.4.46\null }).
Its hypotheses hold:
\begin{enumerate}[label=\textup{(\arabic*)}]
  \item By \lk{corollary.13.4.44}{Corollary\nobreakspace 13.4.44\null } and \lk{proposition.11.2.31}{Proposition\nobreakspace 11.2.31\null }, the strata of $F$ are locally finite, locally closed, and locally polyhedral, and so are their intersections with every compact subpolyhedron of $W_m$ (\lk{lemma.11.1.24}{Lemma\nobreakspace 11.1.24\null }, \lk{definition.11.1.18}{Definition\nobreakspace 11.1.18\null }).
  \item For every $0\leq r\leq j-2$, the map $(v,t,z)\mapsto(\last_r(v),t,z)$ on $\Sigma_r$ is the restriction of the proper map $\last_{n-j+1+r}\colon F^{\leq n-j+1+r}\to\R^{n-j+1+r}$ to the preimage of $\R^r\times J_m\times D$.
  This verifies~\lk{section*.2251}{\textup{{\textup  {(1)}}\null }}.
  \item Let $w\in W_m$ lie in a stratum of $F$ of dimension $b$.
  Since $W\cap F^{\leq n-j}=\varnothing$, $b\geq n-j+1$, and $a=b-(n-j+1)$ is the largest integer in $\{0,\ldots,j-1\}$ with $w\notin\Sigma_{a-1}$.
  By \lk{section*.1471}{Proposition\nobreakspace 13.4.48\null \nobreakspace\textup{{\textup  {(i)}}\null }}, the map $\last_b(v,t,z)=(\last_a(v),t,z)$ on $F^{\geq b}$ has a stratified PL product near $w$ over a product $V\times I\times Z$ of open boxes in $\R^a\times\R\times\R^{n-j}$, with some fibre $N$.
  Over $V\times(I\cap J_m)\times(Z\cap D)$, it restricts to a chart of $(v,t,z)\mapsto(t,\last_a(v))$ with fibre $N\times(Z\cap D)$ that preserves $z$ and $\mathcal L$.
  This verifies~\lk{section*.2252}{\textup{{\textup  {(2)}}\null }}.
\end{enumerate}

\emph{Step~2: the composite $\Psi$.}
Write $G_m(v,t,z)=(g_{m,t,z}(v),t,z)$, and define homeomorphisms $\psi_{t,z}$ of $\R^{j-1}$ by $\psi_{c,z}=\id$ and, successively for $m\geq0$,
\[
  \psi_{t,z}=g_{m,t,z}\circ\psi_{c_m,z}
  \qquad(t\in J_m,\ z\in D).
\]
Both formulas for $\psi_{c_{m+1},z}$ agree since $g_{m+1,c_{m+1},z}=\id$.
Put $\Psi(v,t,z)=(\psi_{t,z}(v),t,z)$.
By induction on $m$, $\Psi$ restricts to a PL homeomorphism of $W_m$ (\lk{lemma.11.1.23}{Lemma\nobreakspace 11.1.23\null }, \lk{section*.1241}{Lemma\nobreakspace 11.1.13\null \nobreakspace\textup{{\textup  {(ii)}}\null }}), and $\Psi(v,t,z)\in A$ if and only if $(v,c,z)\in A$ for every $(v,t,z)\in W_m$ and every $A\in F$.
Hence $\Psi$ is PL on $W_0\cup\cdots\cup W_m$ for every $m$ (\lk{section*.1266}{Lemma\nobreakspace 11.1.38\null \nobreakspace\textup{{\textup  {(ii)}}\null }}), and therefore on $W$ (\lk{section*.1265}{Lemma\nobreakspace 11.1.38\null \nobreakspace\textup{{\textup  {(i)}}\null }}), with PL inverse (\lk{section*.1247}{Lemma\nobreakspace 11.1.17\null \nobreakspace\textup{{\textup  {(i)}}\null }}).
\end{proof}

\begin{lemma}[Global products force skeleton properness]
\label{lem:escfam-product-properness}
Let $n\geq1$, let $Q$ be a parameter polytope (\lk{definition.11.2.39}{Definition\nobreakspace 11.2.39\null }), and let $E$ be a flagged-stratified family over $Q=\DSt{0}\times Q$ (\lk{definition.13.2.25}{Definition\nobreakspace 13.2.25\null }) such that, for every $q\in Q$, the fibre $i_q^*E$ is flag-compact (\lk{definition.13.6.3}{Definition\nobreakspace 13.6.3\null }).
Suppose that for some $q_0\in Q$ there exists a stratified PL isomorphism
\[
  G\colon E_{q_0}\times Q\xrightarrow{\;\cong\;}E
  \qquad\text{over }Q,
\]
where $E_{q_0}=i_{q_0}^*E$.
Then for every $0\leq d\leq n-1$, the map (\lk{notation.13.2.14}{Notation\nobreakspace 13.2.14\null })
\[
  (\last_d,\pr_Q)\colon E^{\leq d}\longrightarrow\R^d\times Q
\]
is proper.
\end{lemma}
\begin{proof}[prf:escfam-product-properness]
We prove by induction on $0\leq d\leq n-1$ that $(\last_d,\pr_Q)\colon E^{\leq d}\to\R^d\times Q$ is proper.
By \lk{lemma.13.4.46}{Lemma\nobreakspace 13.4.46\null }, for every $0\leq d\leq n-1$, $E^{\leq d}$ is a closed subpolyhedron of $\R^n\times Q$.

\emph{Step~1: $G$ may be normalized, and $E_u^{\leq d}=E^{\leq d}\cap(\R^n\times\{u\})$ for every $u\in Q$.}
Because $G\colon E_{q_0}\times Q\xrightarrow{\cong}E$ is a stratified PL isomorphism over $Q$, the strata of $E$ are the images $T_A=G(A\times Q)$ for $A\in E_{q_0}$, of relative spatial dimension $\dim T_A-\dim Q=\dim A$.
For every $u\in Q$ and every $A\in E_{q_0}$, the PL homeomorphism $G(-,u)\colon\R^n\xrightarrow{\cong}\R^n$ satisfies $G(A\times\{u\})=(T_A)_u$, where $(T_A)_u=T_A\cap(\R^n\times\{u\})$ is nonempty and connected.
Hence, for every $u\in Q$, the strata of the component-refined fibre $E_u=i_u^*E$ are the slices $(T_A)_u$ for $A\in E_{q_0}$.
By \lk{lemma.18.1.19}{Lemma\nobreakspace 18.1.19\null }, for every $u\in Q$ and every $0\leq d\leq n-1$, we have $E_u^{\leq d}\times\{u\}=E^{\leq d}\cap(\R^n\times\{u\})$, which we write $E_u^{\leq d}=E^{\leq d}\cap(\R^n\times\{u\})$ upon identifying $\R^n\times\{u\}$ with $\R^n$.
At $u=q_0$, the slice $g_0=\pr_{\R^n}\circ G(-,q_0)$ is a stratified PL automorphism of $E_{q_0}$.
Replacing $G$ by $G\circ(g_0^{-1}\times\id_Q)$ normalizes $G$ so that $G(x,q_0)=(x,q_0)$ for every $x\in\R^n$.

\emph{Step~2: each $\last_d\colon E_u^{\leq d}\to\R^d$ is proper.}
Fix $u\in Q$ and $0\leq d\leq n-1$, and choose a PL flag homeomorphism $h_u\colon\R^n\xrightarrow{\cong}\R^n$ such that $Y_u=\{h_u(A):A\in E_u\}$ is a compact pasting diagram with end radius $R_u>0$ (\lk{definition.13.6.2}{Definition\nobreakspace 13.6.2\null }, \lk{definition.13.6.3}{Definition\nobreakspace 13.6.3\null }).
Then $E_u=h_u^*Y_u$, so \lk{lemma.18.1.13}{Lemma\nobreakspace 18.1.13\null } gives $E_u^{\leq d}=h_u^{-1}(Y_u^{\leq d})$.
By \lk{section*.1514}{Lemma\nobreakspace 13.6.10\null \nobreakspace\textup{{\textup  {(i)}}\null }}, for every $1\leq r\leq n-d$, every stratum of $Y_u$ meeting $\{\abs{y_r}>R_u\}$ has dimension at least $n-r+1\geq d+1>d$, so $Y_u^{\leq d}\subseteq[-R_u,R_u]^{n-d}\times\R^d$.
As a closed subset of $[-R_u,R_u]^{n-d}\times\R^d$ (\lk{lemma.13.4.46}{Lemma\nobreakspace 13.4.46\null }), $Y_u^{\leq d}$ projects properly to $\R^d$.
By \lk{lemma.18.1.14}{Lemma\nobreakspace 18.1.14\null } applied to $h_u$ over $\{\bullet\}$ with $\Sigma=Y_u^{\leq d}$, the map $\last_d\colon E_u^{\leq d}\to\R^d$ is proper.

\emph{Step~3: the base case $d=0$.}
Because $Y_{q_0}$ has finitely many strata (\lk{lemma.13.6.11}{Lemma\nobreakspace 13.6.11\null }), $E_{q_0}$ and $E$ have finitely many strata, and $E_{q_0}^{\leq0}$ is finite.
Hence $E^{\leq0}=G(E_{q_0}^{\leq0}\times Q)$ is compact, so $(\last_0,\pr_Q)\colon E^{\leq0}\to\R^0\times Q$ is proper.

\emph{Step~4: a box $B_d$ and a clopen partition of $T_u\cap(\R^{n-d}\times B_d)$.}
Let $1\leq d\leq n-1$ and assume that $(\last_r,\pr_Q)\colon E^{\leq r}\to\R^r\times Q$ is proper for every $0\leq r<d$.
Suppose, for a contradiction, that $(\last_d,\pr_Q)\colon E^{\leq d}\to\R^d\times Q$ is not proper.
Then some compact subset $K_0\subseteq\R^d\times Q$ has unbounded preimage in $E^{\leq d}$.
Hence there is a sequence $(x^{(\nu)},u^{(\nu)})\in E^{\leq d}$ with $(\last_d x^{(\nu)},u^{(\nu)})\in K_0$ and $\norm{x^{(\nu)}_{\leq n-d}}_\infty\to\infty$.
Passing to a subsequence by compactness of $K_0$ and finiteness of the strata of $E$, we may assume that $(\last_d x^{(\nu)},u^{(\nu)})\to(y^*,u^*)\in\R^d\times Q$ and that every $(x^{(\nu)},u^{(\nu)})$ lies in a single stratum $T$ of $E$; write $y^*=(y^*_{n-d+1},\ldots,y^*_n)$.
By the induction hypothesis at $d-1$, $T\not\subseteq E^{\leq d-1}$, so $\dim T-\dim Q=d$.

Pick $z_0\in T_{u^*}$.
We choose $M_n,M_{n-1},\ldots,M_{n-d+1}>0$ in this order.
Let $n-d+1\leq j\leq n$, put $r=n-j$, and assume $M_m$ has been chosen for $j<m\leq n$.
By the induction hypothesis at $r$, the set
\[
  E^{\leq r}\cap\Bigl(\R^j\times\prod_{m=j+1}^n[-M_m,M_m]\times Q\Bigr)
\]
is compact.
Choose $M_j>1+\max\{\abs{y^*_j},\abs{z_{0,j}}\}$ such that $\abs{x_j}<M_j$ for every point $(x,u)$ of this set.
Define the box
\[
  B_d=\prod_{m=n-d+1}^n[-M_m,M_m]\subseteq\R^d.
\]
Then $y^*,\last_d(z_0)\in\operatorname{int}(B_d)$, and for every $u\in Q$ and every $n-d+1\leq j\leq n$,
\[
  E_u^{\leq n-j}\cap\Bigl(\R^{j-1}\times\{\abs{x_j}\geq M_j\}\times\prod_{m=j+1}^n[-M_m,M_m]\Bigr)=\varnothing.
\]
By Step~2 at $u^*$, $E_{u^*}^{\leq d}\cap(\R^{n-d}\times B_d)$ is compact.
Choose $R>1+\norm{z_{0,\leq n-d}}_\infty$ such that $\norm{x_{\leq n-d}}_\infty<R$ for every $x\in E_{u^*}^{\leq d}\cap(\R^{n-d}\times B_d)$.
The set $(\partial[-R,R]^{n-d})\times B_d\times\{u^*\}$ is compact and disjoint from the closed set $E^{\leq d}$.
Hence there is a neighbourhood $V_1\subseteq Q$ of $u^*$ with $E^{\leq d}\cap((\partial[-R,R]^{n-d})\times B_d\times V_1)=\varnothing$.
Since $G(\{\pr_{E_{q_0}}G^{-1}(z_0,u^*)\}\times Q)\subseteq T$, there is a neighbourhood $V_{u^*}\subseteq V_1$ of $u^*$ such that, for every $u\in V_{u^*}$, $T_u$ meets $(-R,R)^{n-d}\times\operatorname{int}(B_d)$.
Fix $\nu$ large enough that $u^{(\nu)}\in V_{u^*}$, $\last_d(x^{(\nu)})\in\operatorname{int}(B_d)$, and $\norm{x^{(\nu)}_{\leq n-d}}_\infty>R$, put $u=u^{(\nu)}$, and pick $z_{\mathrm{in}}\in T_u\cap((-R,R)^{n-d}\times\operatorname{int}(B_d))$.
Because $T_u\cap((\partial[-R,R]^{n-d})\times B_d)=\varnothing$, we obtain a nonempty clopen partition $T_u\cap(\R^{n-d}\times B_d)=U_{\mathrm{in}}^{(0)}\sqcup U_{\mathrm{out}}^{(0)}$ with
\[
  U_{\mathrm{in}}^{(0)}=T_u\cap\bigl((-R,R)^{n-d}\times B_d\bigr),
  \qquad
  U_{\mathrm{out}}^{(0)}=T_u\cap\bigl((\R^{n-d}\setminus[-R,R]^{n-d})\times B_d\bigr).
\]

\emph{Step~5: the partition extends to $T_u$, contradicting connectedness.}
By \lk{section*.1550}{Theorem\nobreakspace 13.9.1\null \nobreakspace\textup{{\textup  {(i)}}\null }}, $E_u=i_u^*E$ is a flagged-stratified partition of $\FlagR{n}$.
For $0\leq s\leq d$, put $D_{>n-d+s}=\prod_{r=n-d+s+1}^n[-M_r,M_r]$ (with $D_{>n}=\R^0$).
We construct by induction on $0\leq s\leq d$ a clopen partition $T_u\cap(\R^{n-d+s}\times D_{>n-d+s})=U_{\mathrm{in}}^{(s)}\sqcup U_{\mathrm{out}}^{(s)}$ with $z_{\mathrm{in}}\in U_{\mathrm{in}}^{(s)}$ and $x^{(\nu)}\in U_{\mathrm{out}}^{(s)}$.
The base case $s=0$ is given by Step~4.
For the inductive step, let $0\leq s\leq d-1$, assume $U_{\mathrm{in}}^{(s)}\sqcup U_{\mathrm{out}}^{(s)}$ has been constructed, and set $j=n-d+1+s\in\{n-d+1,\ldots,n\}$, so that $j-1\geq n-d\geq1$ and $T_u\cap(\R^{j-1}\times[-M_j,M_j]\times D_{>j})=U_{\mathrm{in}}^{(s)}\sqcup U_{\mathrm{out}}^{(s)}$.

Put $W_j^+=\R^{j-1}\times[M_j,\infty)\times D_{>j}$ and $W_j^-=\R^{j-1}\times(-\infty,-M_j]\times D_{>j}$.
By Step~4, $E_u^{\leq n-j}\cap(W_j^+\cup W_j^-)=\varnothing$.
By Step~2, \lk{lemma.18.2.2}{Lemma\nobreakspace 18.2.2\null } applies to $F=E_u$, the box $D_{>j}$, and the two ends $x_j\geq M_j$ and $x_j\leq-M_j$, and gives homeomorphisms $\Psi_j^\pm\colon W_j^\pm\xrightarrow{\cong}W_j^\pm$, equal to the identity on $\{x_j=\pm M_j\}$, with
\[
  \Psi_j^\pm(v,t,z)\in T_u
  \quad\Longleftrightarrow\quad
  (v,\pm M_j,z)\in T_u.
\]
For $\star\in\{\mathrm{in},\mathrm{out}\}$, define
\begin{equations*}[rL]
  U_\star^{(s+1)}
    &=U_\star^{(s)}
      \cup\Psi_j^+\bigl(\bigl\{(v,t,z)\in W_j^+:(v,M_j,z)\in U_\star^{(s)}\bigr\}\bigr)\\
    &\quad
      \cup\Psi_j^-\bigl(\bigl\{(v,t,z)\in W_j^-:(v,-M_j,z)\in U_\star^{(s)}\bigr\}\bigr).
\end{equations*}
The space $T_u\cap(\R^j\times D_{>j})$ is covered by the three closed subsets $T_u\cap(\R^{j-1}\times[-M_j,M_j]\times D_{>j})$, $T_u\cap W_j^+$, and $T_u\cap W_j^-$, whose only pairwise intersections lie on $\{x_j=\pm M_j\}$, where $\Psi_j^\pm$ restrict to the identity.
Since $U_{\mathrm{in}}^{(s)}$ and $U_{\mathrm{out}}^{(s)}$ form a clopen partition of $T_u\cap(\R^{j-1}\times[-M_j,M_j]\times D_{>j})$ and $\Psi_j^\pm$ are homeomorphisms, $U_{\mathrm{in}}^{(s+1)}$ and $U_{\mathrm{out}}^{(s+1)}$ are disjoint, cover $T_u\cap(\R^j\times D_{>j})$, and have closed intersection with each of those three closed subsets; hence both are closed, and therefore also open, in $T_u\cap(\R^j\times D_{>j})$.
This completes the induction on $s$.

At $s=d$, we obtain a clopen partition $T_u=U_{\mathrm{in}}^{(d)}\sqcup U_{\mathrm{out}}^{(d)}$ with $z_{\mathrm{in}}\in U_{\mathrm{in}}^{(d)}$ and $x^{(\nu)}\in U_{\mathrm{out}}^{(d)}$, contradicting connectedness of $T_u$.
\end{proof}

\begin{notation}[Parameter fibres and vertex fibres]
\label{not:escfam-parameter-fibre}
Let $n,k\geq0$ and $P$ be as in \lk{notation.18.1.12}{Notation\nobreakspace 18.1.12\null }, let $E$ be a flagged-stratified family over $B$ (\lk{definition.13.2.25}{Definition\nobreakspace 13.2.25\null }), and fix $p_0\in P$.
Write $E_{p_0}$ for the base change of $E$ along $\DSt{k}\times\{p_0\}\hookrightarrow B$ (\lk{definition.13.3.2}{Definition\nobreakspace 13.3.2\null }), and for every $0\leq j\leq k$, write $E_{(e_j,p_0)}=i_{(e_j,p_0)}^*E$.
\end{notation}

\needspace{16\baselineskip}
\begin{theorem}[Escape families are the families with row products]
\label{thm:escfam-escape-properness}
Let $n,k\geq0$ and $P$ be as in \lk{notation.18.1.12}{Notation\nobreakspace 18.1.12\null }, and fix $p_0\in P$.
Let $E$ be a flagged-stratified family over $B$ (\lk{definition.13.2.25}{Definition\nobreakspace 13.2.25\null }) such that, for every $b\in B$, the fibre $i_b^*E$ is flag-compact (\lk{definition.13.6.3}{Definition\nobreakspace 13.6.3\null }).
Use \lk{notation.18.2.4}{Notation\nobreakspace 18.2.4\null }.
Then the following three conditions are equivalent:
\begin{enumerate}[label=\textup{(\roman*)}]
  \item\ilb{item:escfam-escape-properness-escape-family} $E\in\Past^+(\FlagR{n}\times B)$ (\lk{definition.13.6.4}{Definition\nobreakspace 13.6.4\null });
  \item\ilb{item:escfam-escape-properness-rowwise-properness} for every $0\leq j\leq k$ and every $0\leq d\leq n-1$, the map (\lk{notation.13.2.14}{Notation\nobreakspace 13.2.14\null })
  \[
    (\last_d,\pr_{S_j})\colon E_{S_j}^{\leq d}\longrightarrow\R^d\times S_j
  \]
  is proper;
  \item\ilb{item:escfam-escape-properness-row-products} for every $0\leq j\leq k$, there exists a stratified PL isomorphism
  \[
    G_j\colon E_{(e_j,p_0)}\times S_j\xrightarrow{\;\cong\;}E|_{\R^n\times S_j}
    \qquad\text{over }S_j.
  \]
\end{enumerate}
Moreover, when $E\in\Past^+(\FlagR{n}\times B)$, each $G_j$ in~\lk{section*.2258}{\textup{{\textup  {(iii)}}\null }} may be chosen normalized so that $G_j(x,e_j,p_0)=(x,e_j,p_0)$ for every $x\in\R^n$.
\end{theorem}
\begin{proof}[prf:escfam-escape-properness]
For $n=0$, every row $S$ of $B$ is connected (\lk{lemma.11.4.7}{Lemma\nobreakspace 11.4.7\null }, \lk{lemma.11.2.40}{Lemma\nobreakspace 11.2.40\null }) and every stratum of $E_S$ admits a row chart of spatial dimension $0$ (\lk{corollary.13.4.44}{Corollary\nobreakspace 13.4.44\null }), hence is open in $S$, so $E$ is the row partition of $B$ and satisfies~\lk{section*.2256}{\textup{{\textup  {(i)}}\null }}--\lk{section*.2258}{\textup{{\textup  {(iii)}}\null }} (\lk{definition.13.6.4}{Definition\nobreakspace 13.6.4\null }) with $G_j=\id_{S_j}$.
Assume $n\geq1$.
Since $E$ is flagged-stratified with flag-compact fibres, the equivalence~\lk{section*.2256}{\textup{{\textup  {(i)}}\null }}$\;\Leftrightarrow\;$\lk{section*.2257}{\textup{{\textup  {(ii)}}\null }} is \lk{section*.1507}{Definition\nobreakspace 13.6.4\null \nobreakspace\textup{{\textup  {(2)}}\null }}.
Recall the cumulative heights $1\equiv T_0\geq T_1\geq\cdots\geq T_k\geq T_{k+1}\equiv0$ on $\DSt{k}$ (\lk{definition.13.4.1}{Definition\nobreakspace 13.4.1\null }, \lk{lemma.13.4.2}{Lemma\nobreakspace 13.4.2\null }), so that $\Row_j^k=\{t\in\Delta^k:T_j(t)>0,\ T_{j+1}(t)=0\}$.

\emph{Step~1: \lk{section*.2257}{\textup{{\textup  {(ii)}}\null }} implies \lk{section*.2258}{\textup{{\textup  {(iii)}}\null }} with normalized $G_j$.}
Assume~\lk{section*.2257}{\textup{{\textup  {(ii)}}\null }}, so $E\in\Past^+(\FlagR{n}\times B)$, and fix $0\leq j\leq k$.
Put $F=E_{(e_j,p_0)}=i_{(e_j,p_0)}^*E$.

\emph{Step~1a: for every $m\geq0$, $U_m\colon F\times K_m\xrightarrow{\cong}E|_{K_m}$ is a normalized stratified PL isomorphism.}
For each integer $m\geq0$, define
\[
  K_m=\bigl\{t\in\Row_j^k:T_j(t)\geq 2^{-m}\bigr\}\times P,
  \qquad
  O_m=\bigl\{t\in\Row_j^k:T_j(t)>2^{-m}\bigr\}\times P.
\]
In the cumulative coordinates of \lk{lemma.13.4.2}{Lemma\nobreakspace 13.4.2\null }, each $K_m$ is a parameter polytope containing $(e_j,p_0)$.
By \lk{lemma.18.1.20}{Lemma\nobreakspace 18.1.20\null }, for every $m\geq0$ we have $E|_{K_m}\in\Past^+(\FlagR{n}\times K_m)$, and for every $0\leq d\leq n-1$ the skeleton $(E|_{K_m})^{\leq d}=E_{S_j}^{\leq d}\cap(\R^n\times K_m)$ is closed (\lk{lemma.13.4.46}{Lemma\nobreakspace 13.4.46\null }).
For each $m\geq0$, apply \lk{lemma.18.2.1}{Lemma\nobreakspace 18.2.1\null } in base degree~$0$ with $X=\{\bullet\}$, parameter polytope $K_m$, basepoint $(e_j,p_0)$, $f_0\equiv1$, $f_1\equiv0$, $\mathcal L=E|_{K_m}$, and, for every $0\leq d\leq n-1$, $\Sigma_d=(E|_{K_m})^{\leq d}$.
Hypothesis~\lk{section*.2251}{\textup{{\textup  {(1)}}\null }} holds by \lk{section*.1507}{Definition\nobreakspace 13.6.4\null \nobreakspace\textup{{\textup  {(2)}}\null }}, and hypothesis~\lk{section*.2252}{\textup{{\textup  {(2)}}\null }} holds by \lk{corollary.13.4.44}{Corollary\nobreakspace 13.4.44\null } and \lk{proposition.13.4.48}{Proposition\nobreakspace 13.4.48\null }.
Hence \lk{lemma.18.2.1}{Lemma\nobreakspace 18.2.1\null } yields a global PL homeomorphism $U_m\colon\R^n\times K_m\xrightarrow{\cong}\R^n\times K_m$ over $K_m$ with $U_m(x,e_j,p_0)=(x,e_j,p_0)$ for every $x\in\R^n$ and $U_m((A'\cap(\R^n\times\{(e_j,p_0)\}))\times K_m)=A'$ for every $A'\in E|_{K_m}$.
Since each $A'\in E|_{K_m}$ is connected, these intersections are the strata of $i_{(e_j,p_0)}^*(E|_{K_m})=F$ (\lk{section*.1381}{Lemma\nobreakspace 13.3.3\null \nobreakspace\textup{{\textup  {(i)}}\null }}), so $U_m\colon F\times K_m\xrightarrow{\cong}E|_{K_m}$ is a normalized stratified PL isomorphism over $K_m$.
When $j=0$, we have $T_0\equiv1$ and $K_0=S_0$, so $G_0=U_0$ already proves Step~1.
Assume henceforth that $j\geq1$; then each $O_m$ is open in $S_j$, $K_m\subseteq O_{m+1}\subseteq K_{m+1}$, and $\bigcup_{m\geq1}O_m=S_j$.

\emph{Step~1b: there are normalized stratified PL isomorphisms $H_m\colon F\times K_m\xrightarrow{\cong}E|_{K_m}$ with $H_{m+1}|_{F\times K_m}=H_m$.}
In cumulative coordinates (\lk{lemma.13.4.2}{Lemma\nobreakspace 13.4.2\null }), the PL maps (\lk{proposition.A.11.5}{Proposition\nobreakspace A.11.5\null }, \lk{proposition.A.11.2}{Proposition\nobreakspace A.11.2\null })
\[
  r_m\colon K_{m+1}\longrightarrow K_m,
  \qquad
  r_m(T_1,\ldots,T_k,p)=\bigl(\max\{T_1,2^{-m}\},\ldots,\max\{T_j,2^{-m}\},0,\ldots,0,p\bigr),
\]
are retractions onto $K_m$.
We construct $H_m$ inductively for $m\geq0$.
Set $H_0=U_0$.
Given $H_m$, for every $A\in F$ the connected intersection $U_{m+1}(A\times K_{m+1})\cap(\R^n\times K_m)=U_{m+1}(A\times K_m)$ is the unique stratum of $E|_{K_m}$ containing $A\times\{(e_j,p_0)\}$ (\lk{section*.1381}{Lemma\nobreakspace 13.3.3\null \nobreakspace\textup{{\textup  {(i)}}\null }}), which also equals $H_m(A\times K_m)$.
Thus $D_m=(U_{m+1}|_{F\times K_m})^{-1}\circ H_m\colon\R^n\times K_m\xrightarrow{\cong}\R^n\times K_m$, written $D_m(x,b)=(d_{m,b}(x),b)$, is a PL homeomorphism over $K_m$ satisfying $D_m(A\times K_m)=A\times K_m$ for every $A\in F$.
Applying \lk{lemma.13.5.12}{Lemma\nobreakspace 13.5.12\null } with base $\{\bullet\}$ and parameter substitution $r_m\colon K_{m+1}\to K_m$ yields a PL homeomorphism $\widetilde D_m\colon\R^n\times K_{m+1}\xrightarrow{\cong}\R^n\times K_{m+1}$ over $K_{m+1}$,
\[
  \widetilde D_m(x,b)=\bigl(d_{m,r_m(b)}(x),b\bigr),
\]
satisfying $\widetilde D_m(A\times K_{m+1})=A\times K_{m+1}$ for every $A\in F$ and $\widetilde D_m|_{F\times K_m}=D_m$.
Put $H_{m+1}=U_{m+1}\circ\widetilde D_m$.
Then $H_{m+1}\colon F\times K_{m+1}\xrightarrow{\cong}E|_{K_{m+1}}$ is a normalized stratified PL isomorphism over $K_{m+1}$ with $H_{m+1}|_{F\times K_m}=H_m$.

\emph{Step~1c: the $H_m$ glue to a normalized PL homeomorphism $G_j$ over $S_j$.}
Because $H_{m+1}|_{F\times K_m}=H_m$ for every $m\geq0$, the family $\{H_m\}_{m\geq0}$ glues to a bijection $G_j\colon\R^n\times S_j\to\R^n\times S_j$ over $S_j$ satisfying $G_j(x,e_j,p_0)=(x,e_j,p_0)$ for every $x\in\R^n$.
On each member of the open cover $\{\R^n\times O_m\}_{m\geq1}$ of $\R^n\times S_j$, the induced PL structures from $\R^n\times K_m$ and from $\R^n\times S_j$ coincide (\lk{lemma.11.1.19}{Lemma\nobreakspace 11.1.19\null }), and $G_j$ and $G_j^{-1}$ coincide with $H_m$ and $H_m^{-1}$.
Hence $G_j$ is a PL homeomorphism over $S_j$ (\lk{section*.1265}{Lemma\nobreakspace 11.1.38\null \nobreakspace\textup{{\textup  {(i)}}\null }}, \lk{section*.1247}{Lemma\nobreakspace 11.1.17\null \nobreakspace\textup{{\textup  {(i)}}\null }}).

\emph{Step~1d: $G_j$ maps the strata of $F\times S_j$ bijectively onto the strata of $E|_{\R^n\times S_j}$.}
For each $A\in F$, denote by $T(A)$ the unique stratum of $E|_{\R^n\times S_j}$ containing $A\times\{(e_j,p_0)\}$.
For every $A\in F$ and every $m\geq0$, the connected stratum $H_m(A\times K_m)$ of $E|_{K_m}$ contains $A\times\{(e_j,p_0)\}$ and therefore lies in $T(A)$; hence $G_j(A\times S_j)\subseteq T(A)$.
Conversely, let $T$ be a stratum of $E|_{\R^n\times S_j}$.
Every point of $T$ lies in $\R^n\times O_m$ for some $m\geq1$ and hence in $H_m(A\times O_m)\subseteq G_j(A\times S_j)\subseteq T(A)$ for a unique $A\in F$; thus $T(A)=T$, and therefore
\[
  T=\bigsqcup_{\substack{A\in F\\ T(A)=T}}G_j(A\times S_j).
\]
For every $A\in F$ with $T(A)=T$ and every $m\geq1$, since $T$ is a PL manifold (\lk{section*.1296}{Proposition\nobreakspace 11.2.31\null \nobreakspace\textup{{\textup  {(i)}}\null }}), every point of $H_m(A\times O_m)$ admits a connected open neighbourhood $U\subseteq T\cap(\R^n\times O_m)$, which meets the connected component $H_m(A\times K_m)$ of $T\cap(\R^n\times K_m)$ and therefore satisfies $U\subseteq H_m(A\times K_m)\cap(\R^n\times O_m)=H_m(A\times O_m)$.
Hence, for every $A\in F$ with $T(A)=T$, the set $G_j(A\times S_j)=\bigcup_{m\geq1}H_m(A\times O_m)$ is open in the connected space $T$.
Consequently, there is a unique $A\in F$ with $T(A)=T$, and $T=G_j(A\times S_j)$.
Thus $G_j\colon F\times S_j\xrightarrow{\cong}E|_{\R^n\times S_j}$ is a normalized stratified PL isomorphism over $S_j$.

\emph{Step~2: \lk{section*.2258}{\textup{{\textup  {(iii)}}\null }} implies \lk{section*.2257}{\textup{{\textup  {(ii)}}\null }}.}
Assume~\lk{section*.2258}{\textup{{\textup  {(iii)}}\null }}, fix $0\leq j\leq k$ and $0\leq d\leq n-1$, and let $C\subseteq\R^d\times S_j$ be a nonempty compact subset.
Put $K=\{e_0\}$ if $j=0$; if $j\geq1$, pick $\varepsilon\in(0,1)$ with $\varepsilon\leq\min_{t\in\pr_{\Row_j^k}(C)}T_j(t)$ and set $K=\{t\in\Delta^k:T_j(t)\geq\varepsilon,\ T_{j+1}(t)=0\}\subseteq\Row_j^k$.
Then $Q=K\times P\subseteq S_j$ is a parameter polytope containing $\pr_{S_j}(C)$ and $q_0=(e_j,p_0)$ (\lk{lemma.13.4.2}{Lemma\nobreakspace 13.4.2\null }).
By \lk{lemma.18.1.20}{Lemma\nobreakspace 18.1.20\null }, $E|_Q$ is a flagged-stratified family over $Q$ with $(E|_Q)^{\leq d}=E_{S_j}^{\leq d}\cap(\R^n\times Q)$, and for every $q\in Q$, its fibre $i_q^*(E|_Q)=i_q^*E$ is flag-compact (\lk{section*.1381}{Lemma\nobreakspace 13.3.3\null \nobreakspace\textup{{\textup  {(i)}}\null }}).
For every stratum $A\in E_{(e_j,p_0)}$, the intersection $G_j(A\times S_j)\cap(\R^n\times Q)=G_j(A\times Q)$ is connected, so the strata of $E|_Q$ are the sets $G_j(A\times Q)$ for $A\in E_{(e_j,p_0)}$.
Hence $G_j|_Q\colon E_{(e_j,p_0)}\times Q\xrightarrow{\cong}E|_Q$ is a stratified PL isomorphism over $Q$.
By \lk{lemma.18.2.3}{Lemma\nobreakspace 18.2.3\null } at $q_0=(e_j,p_0)$, the map $(\last_d,\pr_Q)\colon(E|_Q)^{\leq d}\to\R^d\times Q$ is proper, so the preimage of $C$ in $E_{S_j}^{\leq d}$ is compact.
Since $\R^d\times S_j$ is locally compact Hausdorff, $(\last_d,\pr_{S_j})\colon E_{S_j}^{\leq d}\to\R^d\times S_j$ is proper.
\end{proof}

\begin{theorem}[Escape families split over the parameter polytope]
\label{thm:escfam-external-splitting}
Let $n,k\geq0$ and $P$ be as in \lk{notation.18.1.12}{Notation\nobreakspace 18.1.12\null }, let $E\in\Past^+(\FlagR{n}\times B)$ (\lk{definition.13.6.4}{Definition\nobreakspace 13.6.4\null }), and fix $p_0\in P$.
With $E_{p_0}$ as in \lk{notation.18.2.4}{Notation\nobreakspace 18.2.4\null }, there exists a stratified PL isomorphism
\[
  J\colon E_{p_0}\times P\xrightarrow{\;\cong\;}E
  \qquad\text{over }B
\]
such that, for every $(x,t)\in\R^n\times\DSt{k}$, $J(x,t,p_0)=(x,t,p_0)$.
\end{theorem}
\begin{proof}[prf:escfam-external-splitting]
For $n=0$, $E=B$ and $J=\id_B$; assume $n\geq1$.
Recall the cumulative heights $1\equiv T_0\geq T_1\geq\cdots\geq T_k\geq T_{k+1}\equiv0$ on $\DSt{k}$ (\lk{definition.13.4.1}{Definition\nobreakspace 13.4.1\null }, \lk{lemma.13.4.2}{Lemma\nobreakspace 13.4.2\null }), so that $\Row_j^k=\{t\in\Delta^k:T_j(t)>0,\ T_{j+1}(t)=0\}$.
By \lk{lemma.13.4.46}{Lemma\nobreakspace 13.4.46\null }, for every $0\leq d\leq n-1$, $E^{\leq d}$ is closed in $\R^n\times B$.
Apply \lk{lemma.18.2.1}{Lemma\nobreakspace 18.2.1\null } to $E$ with $X=\DSt{k}$, $Q=P$, $q_0=p_0$, $f_j=T_j$, $\mathcal L=E$, and $\Sigma_d=E^{\leq d}$.
For every $0\leq j\leq k$ and every $\varepsilon>0$, the set $K_j^{\mathrm{row}}(\varepsilon)=\{t\in\Row_j^k:T_j(t)\geq\varepsilon\}$ is closed in $\Row_j^k$, so \lk{section*.1507}{Definition\nobreakspace 13.6.4\null \nobreakspace\textup{{\textup  {(2)}}\null }} verifies~\lk{section*.2251}{\textup{{\textup  {(1)}}\null }}, and \lk{theorem.13.4.39}{Theorem\nobreakspace 13.4.39\null } verifies~\lk{section*.2252}{\textup{{\textup  {(2)}}\null }} (\lk{lemma.13.4.45}{Lemma\nobreakspace 13.4.45\null }).
Thus \lk{lemma.18.2.1}{Lemma\nobreakspace 18.2.1\null } yields a global PL homeomorphism $J\colon(\R^n\times\DSt{k})\times P\xrightarrow{\cong}\R^n\times\DSt{k}\times P$ over $B$ with $J(x,t,p_0)=(x,t,p_0)$ for every $(x,t)\in\R^n\times\DSt{k}$ and $J((A\cap(\R^n\times\DSt{k}\times\{p_0\}))\times P)=A$ for every stratum $A\in E$.
Since $J$ is a homeomorphism and each stratum $A\in E$ is connected, every intersection $A\cap(\R^n\times\DSt{k}\times\{p_0\})$ is nonempty and connected.
These intersections are therefore the strata of the base change $E_{p_0}$ of $E$ along $\DSt{k}\times\{p_0\}\hookrightarrow B$.
Hence $J\colon E_{p_0}\times P\xrightarrow{\cong}E$ is a stratified PL isomorphism over $B$ restricting to the identity over $p_0$.
\end{proof}

\begin{example}[Escape depends on the stratification of the base]
\label{ex:escfam-properness-contrast}
Let $f\colon(0,1]\to\R$ be the locally finite PL function affine on each $[\tfrac{1}{m+1},\tfrac1m]$ with $f(\tfrac1m)=m$ for every $m\geq1$; then $f(t)\to+\infty$ as $t\to0^+$.
Put
\begin{equations*}[rCl]
  \Gamma_f & = & \bigl\{(f(t),t):t\in(0,1]\bigr\},\\
  U_- & = & \bigl\{(x,t)\in\R\times(0,1]:x<f(t)\bigr\},\\
  U_+ & = & \bigl\{(x,t)\in\R\times(0,1]:x>f(t)\bigr\}.
\end{equations*}
\begin{enumerate}[label=\textup{(\roman*)}]
  \item\ilb{item:escfam-properness-contrast-escaping-point-directed-interval} Over $\DSt{1}$, identified with $[0,1]$ stratified into $\{0\}$ and $(0,1]$, the partition $E_1=\{\R\times\{0\},\,\Gamma_f,\,U_-,\,U_+\}$ of $\R\times\DSt{1}$ belongs to $\Past^+(\FlagR{1}\times\DSt{1})$: a $1$-simplex of $\PastR[+]{1}$ whose point $f(t)$ escapes to $+\infty$ as $t\to0^+$.
  \item\ilb{item:escfam-properness-contrast-failure-unmarked-interval} Over $P=[0,1]$ with one unmarked stratum, the partition $E_0=\{\Gamma_f,\,U_-\cup(\R\times\{0\}),\,U_+\}$ of $\R\times P$ is a flagged-stratified family with compact fibres in $\Past(\FlagR{1})$, yet $E_0\notin\Past^+(\FlagR{1}\times P)$.
\end{enumerate}
\end{example}
\begin{proof}[prf:escfam-properness-contrast]
Since $f$ is the piecewise-affine interpolant of the convex function $1/t$ at $t=1/m$ for $m\geq1$, we have $f(t)\geq1/t$ for every $t\in(0,1]$.
Hence, for every $M>0$, the compact box $[-M,M]\times[0,1]$ meets $\Gamma_f$ only on $t\geq\tfrac{1}{M+1}$, where $\Gamma_f$ is a finite union of closed segments, so $\Gamma_f$ is closed in $\R\times[0,1]$ and disjoint from $\R\times\{0\}$.
In particular, for every $x_0\in\R$ and $0<\varepsilon<(1+\max\{0,x_0+1\})^{-1}$, the open neighbourhood $(x_0-1,x_0+1)\times[0,\varepsilon)$ avoids $\Gamma_f$ and lies in $U_-\cup(\R\times\{0\})$.
For $M\in\Z$, put $S_M=[M,M+1]\times[0,1]$.
Then $\Gamma_f\cap S_M$ is:
\begin{enumerate}[label=\textup{(\arabic*)}]
  \item empty if $M<0$;
  \item the point $(1,1)$ if $M=0$;
  \item the segment from $(M,\tfrac1M)$ to $(M+1,\tfrac{1}{M+1})$ if $M\geq1$.
\end{enumerate}
Thus $\Gamma_f\cap S_M$ cuts $S_M$ into at most two compact convex cells.
The cells of $S_{M-1}$ and those of $S_M$ subdivide the common edge $\{M\}\times[0,1]$ in the same way, with vertices $(M,0)$, $(M,1)$ and, when $M\geq2$, $(M,\tfrac1M)$.
Hence these compact convex cells and their faces across all $M\in\Z$ form a locally finite complex of compact convex cells on $\R\times[0,1]$ (\lk{proposition.A.11.5}{Proposition\nobreakspace A.11.5\null }); choosing a total vertex order and subdividing without new vertices (\lk{proposition.A.11.13}{Proposition\nobreakspace A.11.13\null }) yields a locally finite triangulation of $\R\times[0,1]$ compatible with both $E_1$ and $E_0$.

Over $(0,1]$, $(x,t)\mapsto(x-f(t),t)$ identifies both $E_1$ and $E_0$ locally with $(\{0\}\subset\R)\times(0,1]\in\PLStrat$.
Near $(x_0,0)$, $E_1$ restricts to $(x_0-1,x_0+1)\times[0,\varepsilon)_{\mathrm{st}}\in\PLStrat$ and $E_0$ to unstratified $(x_0-1,x_0+1)\times[0,\varepsilon)\in\PLStrat$.
Thus $E_1$ and $E_0$ are flagged-stratified families (\lk{lemma.11.3.11}{Lemma\nobreakspace 11.3.11\null }, \lk{proposition.13.4.48}{Proposition\nobreakspace 13.4.48\null }) with fibre $\R\in\Past(\FlagR{1})$ at $t=0$ and $\{f(t)\}\subset\R$ in $\Past(\FlagR{1})$ for $t>0$.
For~\lk{section*.2261}{\textup{{\textup  {(i)}}\null }}, $(E_1)_{\{0\}}^{\leq0}=\varnothing$ is proper over $\{0\}$ and $\pr_{(0,1]}\colon(E_1)_{(0,1]}^{\leq0}=\Gamma_f\to(0,1]$ is a homeomorphism, so $E_1\in\Past^+(\FlagR{1}\times\DSt{1})$ by \lk{theorem.18.2.5}{Theorem\nobreakspace 18.2.5\null }.
For~\lk{section*.2262}{\textup{{\textup  {(ii)}}\null }}, $E_0^{\leq0}=\Gamma_f$ is noncompact over compact $P=[0,1]$, so $E_0\notin\Past^+(\FlagR{1}\times P)$ by \lk{theorem.18.2.5}{Theorem\nobreakspace 18.2.5\null }.
\end{proof}

In dimensions one and two, the first condition of \lk{definition.13.6.4}{Definition\nobreakspace 13.6.4\null } follows from the second.

\begin{lemma}[In dimensions one and two, proper skeleta give flag-compact fibres]
\label{lem:escfam-low-dimensional-flag-compactness}
Let $n\in\{1,2\}$, let $k\geq0$ and $P$ be as in \lk{notation.18.1.12}{Notation\nobreakspace 18.1.12\null }, and let $E$ be a flagged-stratified family over $B$ (\lk{definition.13.2.25}{Definition\nobreakspace 13.2.25\null }) such that, for every $0\leq j\leq k$ and every $0\leq d\leq n-1$, the map $(\last_d,\pr_{S_j})\colon E_{S_j}^{\leq d}\to\R^d\times S_j$ is proper (\lk{notation.13.2.14}{Notation\nobreakspace 13.2.14\null }).
Then every fibre of $E$ is flag-compact (\lk{definition.13.6.3}{Definition\nobreakspace 13.6.3\null }), and $E\in\Past^+(\FlagR{n}\times B)$ (\lk{definition.13.6.4}{Definition\nobreakspace 13.6.4\null }).
\end{lemma}
\begin{proof}[prf:escfam-low-dimensional-flag-compactness]
Let $b\in B$, and put $F=i_b^*E$, a flagged-stratified family over $\{\bullet\}$ (\lk{section*.1550}{Theorem\nobreakspace 13.9.1\null \nobreakspace\textup{{\textup  {(i)}}\null }}).
By \lk{lemma.18.1.19}{Lemma\nobreakspace 18.1.19\null }, $\last_d\colon F^{\leq d}\to\R^d$ is proper for every $0\leq d\leq n-1$.
In particular, $F^{\leq0}$ is compact; choose $M>0$ with $F^{\leq0}\subseteq(-M,M)^n$.
The $n$-dimensional strata of a flagged-stratified partition of $\R^n$ are open (\lk{section*.1372}{Definition\nobreakspace 13.2.19\null \nobreakspace\textup{{\textup  {(ii)}}\null }}), so every connected subset disjoint from its $(n-1)$-skeleton lies in one stratum.

Let $n=1$.
Each of the rays $\{x>M\}$ and $\{x<-M\}$ is disjoint from $F^{\leq0}$ and therefore lies in one stratum of $F$.
Hence $M$ is an end radius of $F$ (\lk{definition.13.6.2}{Definition\nobreakspace 13.6.2\null }), and $F$ is flag-compact.

Let $n=2$, and write $(x,y)$ for the coordinates of $\R^2$.
Since $F^{\leq0}\cap\{\abs{y}\geq M\}=\varnothing$, \lk{lemma.18.2.2}{Lemma\nobreakspace 18.2.2\null } with $j=2$ and $D=\R^0$ gives PL homeomorphisms of $\{y\geq M\}$ and of $\{y\leq-M\}$.
Together with the identity on $\{\abs{y}\leq M\}$, they glue to a PL homeomorphism $H(x,y)=(H_y(x),y)$ of $\R^2$ (\lk{section*.1266}{Lemma\nobreakspace 11.1.38\null \nobreakspace\textup{{\textup  {(ii)}}\null }}, \lk{section*.1247}{Lemma\nobreakspace 11.1.17\null \nobreakspace\textup{{\textup  {(i)}}\null }}) such that, for every $(x,y)\in\R^2$ and every $A\in F$,
\[
  H(x,y)\in A
  \quad\Longleftrightarrow\quad
  \bigl(x,\max\{-M,\min\{y,M\}\}\bigr)\in A.
\]
For $x<x'$, the continuous function $y\mapsto H_y(x')-H_y(x)$ has no zero and is positive at $y=0$.
Hence every $H_y$ is increasing, and $H$ is a PL flag homeomorphism (\lk{definition.13.2.3}{Definition\nobreakspace 13.2.3\null }).
By \lk{lemma.18.1.13}{Lemma\nobreakspace 18.1.13\null }, $H^*F=\{H^{-1}(A):A\in F\}$ is flagged-stratified with $(H^*F)^{\leq1}=H^{-1}(F^{\leq1})$.

By the displayed equivalence, $H^*F$ is invariant under translation in $y$ on $\{y>M\}$ and on $\{y<-M\}$.
Since $\last_1\colon F^{\leq1}\to\R$ is proper, there is $R>M$ with $F^{\leq1}\cap(\R\times[-M,M])\subseteq(-R,R)\times[-M,M]$, and the displayed equivalence gives $(H^*F)^{\leq1}\subseteq(-R,R)\times\R$.
Therefore each of the half-planes $\{x>R\}$ and $\{x<-R\}$ lies in one stratum of $H^*F$.
Hence $R$ is an end radius of $H^*F$ (\lk{definition.13.6.2}{Definition\nobreakspace 13.6.2\null }), and $H^{-1}$ shows that $F$ is flag-compact.
\end{proof}

\section{Zooms along admissible PL flag charts}\label{sec:escfam-zooms}

For an admissible PL flag chart $e$ of $Y$, a zoom parameter $\varphi\in\mathcal Z_1(e)_0$ deforms $e$ to the identity, and the zoom $Z(e,\varphi)$ is an escape family from $e^*Y$ to $Y$ (\lk{lemma.18.3.10}{Lemma\nobreakspace 18.3.10\null }).
The path components of zooms are the inert morphisms of $\PastR[+]{n}$ (\lk{definition.18.4.5}{Definition\nobreakspace 18.4.5\null }).

\begin{definition}[Admissible PL flag charts]
\label{def:escfam-admissible-chart}
Let $n\geq1$ and let $Y\in\Past(\FlagR{n})$ be a compact pasting diagram (\lk{definition.13.6.2}{Definition\nobreakspace 13.6.2\null }).
An \emph{admissible PL flag chart} of $Y$ is a PL flag embedding $e\colon\R^n\to\R^n$ (\lk{definition.13.2.3}{Definition\nobreakspace 13.2.3\null }) such that the component pullback $e^*Y$ belongs to $\Past(\FlagR{n})$.
\end{definition}

\begin{definition}[Zoom parameters]
\label{def:escfam-zoom-parameters}
Let $n\geq1$ and let $e\colon\R^n\to\R^n$ be a PL flag embedding (\lk{definition.13.2.3}{Definition\nobreakspace 13.2.3\null }).
\begin{enumerate}[label=\textup{(\arabic*)}]
  \item\ilb{item:escfam-zoom-parameters-simplicial-set} The \emph{simplicial set of zoom parameters} $\mathcal Z(e)$ has as its $p$-simplices ($p\geq0$) the PL maps
  \[
    \varphi\colon\R^n\times(0,1]\times\Delta^p\longrightarrow\R^n
  \]
  satisfying the following two conditions, where $\varphi_{t,s}=\varphi(-,t,s)$ for every $(t,s)\in(0,1]\times\Delta^p$: the map $(x,t,s)\mapsto(\varphi(x,t,s),t,s)$ is a PL flag homeomorphism of $\R^n\times(0,1]\times\Delta^p$ over $(0,1]\times\Delta^p$, and for every compact subset $C\subseteq\R^n$ there exists $\varepsilon\in(0,1]$ such that, for every $t\in(0,\varepsilon]$ and every $s\in\Delta^p$, $\varphi_{t,s}|_C=e|_C$.
  Simplicial operators act by pullback along affine maps of simplices.
  \item\ilb{item:escfam-zoom-parameters-ending-identity} The subcomplex $\mathcal Z_1(e)\subseteq\mathcal Z(e)$ of \emph{zoom parameters ending at the identity} consists of those $p$-simplices $\varphi\in\mathcal Z(e)_p$ satisfying $\varphi(x,1,s)=x$ for every $(x,s)\in\R^n\times\Delta^p$.
\end{enumerate}
\end{definition}

\begin{construction}[Zoom families]
\label{con:escfam-zoom-family}
Let $n\geq1$, let $e\colon\R^n\to\R^n$ be a PL flag embedding, let $\varphi\in\mathcal Z(e)_p$ (\lk{definition.18.3.2}{Definition\nobreakspace 18.3.2\null }), and let $Y$ be a flagged-stratified family over $\{\bullet\}$ (\lk{definition.13.2.25}{Definition\nobreakspace 13.2.25\null }).
Identify $\DSt{1}$ with $[0,1]$ via $t=T_1(t_0,t_1)=t_1$ (\lk{definition.13.4.1}{Definition\nobreakspace 13.4.1\null }), so that $e_0$ corresponds to $0$ and $e_1$ to $1$.
Define $\widetilde\varphi\colon\R^n\times\DSt{1}\times\Delta^p\to\R^n$ by
\[
  \widetilde\varphi(x,t,s)=
  \left\{\begin{equations*}[l'l][t]
    e(x), & t=0,\\
    \varphi(x,t,s), & t\in(0,1],
  \end{equations*}\right.
\]
put
\[
  \Omega_e=\bigl(e(\R^n)\times\{e_0\}\times\Delta^p\bigr)\cup\bigl(\R^n\times\Row_1^1\times\Delta^p\bigr),
\]
the set $\Omega$ of \lk{construction.18.1.16}{Construction\nobreakspace 18.1.16\null } for $U_0=e(\R^n)$ and $U_1=\R^n$, and define $\Phi_\varphi\colon\R^n\times\DSt{1}\times\Delta^p\to\Omega_e$ by
\[
  \Phi_\varphi(x,t,s)=\bigl(\widetilde\varphi(x,t,s),\,t,\,s\bigr).
\]
The \emph{zoom family} is $Z(e,\varphi)=\Phi_\varphi^*(Y;\Omega_e)$ (\lk{construction.18.1.16}{Construction\nobreakspace 18.1.16\null }).
\end{construction}

\begin{convention}[Zero-dimensional zooms]
\label{conv:escfam-zero-dimensional-zooms}
For $n=0$, $e=\id_{\R^0}$ is the sole \emph{PL flag embedding} and \emph{PL flag homeomorphism} of $\R^0$, and the sole \emph{admissible PL flag chart} of $Y=\R^0$.
Put $\mathcal Z(e)=\mathcal Z_1(e)=\Delta^0$, and write its unique $p$-simplex as the map $\varphi\colon\R^0\times(0,1]\times\Delta^p\to\R^0$ with $\varphi_{t,s}=\id_{\R^0}$ for every $(t,s)\in(0,1]\times\Delta^p$.
Put $\Omega_e=\R^0\times\DSt{1}\times\Delta^p$ and $\Phi_\varphi=\id_{\Omega_e}$; the \emph{zoom family} $Z(e,\varphi)=\Phi_\varphi^*(Y;\Omega_e)$ is the row partition $\DSt{1}\times\Delta^p$.
\end{convention}

\begin{construction}[The median zoom]
\label{con:escfam-median-zoom}
Let $n\geq1$, let $e\colon\R^n\to\R^n$ be a PL flag embedding (\lk{definition.13.2.3}{Definition\nobreakspace 13.2.3\null }, \lk{notation.18.1.2}{Notation\nobreakspace 18.1.2\null }), and let $a\colon[0,1)\to[0,\infty)$ be the growth function of \lk{construction.18.1.6}{Construction\nobreakspace 18.1.6\null }.
Define $R\colon(0,1]\to[0,\infty)$ by setting $R(t)=a(1-t)$ for every $t\in(0,1]$.
The \emph{median zoom} of $e$ is the map $\Med_e\colon\R^n\times(0,1]\to\R^n$ given, for every $(x,t)\in\R^n\times(0,1]$, by
\[
  \Med_e(x,t)=\Med(e\circ\pr_{\R^n},R)(x,t)
\]
using \lk{construction.18.1.4}{Construction\nobreakspace 18.1.4\null } over the parameter polyhedron $(0,1]$.
\end{construction}

\begin{lemma}[The median zoom is a zoom parameter]
\label{lem:escfam-median-zoom}
Let $n\geq1$, $e$, $R$, and $\Med_e$ be as in \lk{construction.18.3.5}{Construction\nobreakspace 18.3.5\null }.
Then the function $R$ is locally finite PL on $(0,1]$ with $R(1)=0$ and $\lim_{t\to0^+}R(t)=+\infty$, and $\Med_e\in\mathcal Z_1(e)_0$ (\lk{section*.2266}{Definition\nobreakspace 18.3.2\null \nobreakspace\textup{{\textup  {(2)}}\null }}).
Moreover, for every $t\in(0,1]$ and every $x\in\R^n$ with $e(x)=x$, we have $\Med_e(x,t)=x$.
\end{lemma}
\begin{proof}[prf:escfam-median-zoom]
By \lk{construction.18.1.6}{Construction\nobreakspace 18.1.6\null }, $a$ is locally finite PL on $[0,1)$, and for every integer $m\geq1$, $a(1-\tfrac1m)=m-1$.
Hence $R(t)=a(1-t)$ is locally finite PL on $(0,1]$ with $R(\tfrac1m)=m-1$ for every $m\geq1$; in particular, $R(1)=0$, $R(t)\geq0$ for every $t\in(0,1]$, and $\lim_{t\to0^+}R(t)=+\infty$.
The PL map $e\circ\pr_{\R^n}$ is upper triangular with strictly increasing coordinate functions since $e$ is a flag embedding (\lk{definition.13.2.3}{Definition\nobreakspace 13.2.3\null }).
It is thus an input to \lk{construction.18.1.4}{Construction\nobreakspace 18.1.4\null } with $P=(0,1]$, and the resulting map is $\Med_e$ by \lk{construction.18.3.5}{Construction\nobreakspace 18.3.5\null }.
By \lk{section*.2226}{Lemma\nobreakspace 18.1.5\null \nobreakspace\textup{{\textup  {(i)}}\null }}, $(x,t)\mapsto(\Med_e(x,t),t)$ is a PL flag homeomorphism of $\R^n\times(0,1]$ over $(0,1]$.
Since $R(1)=0$, \lk{section*.2229}{Lemma\nobreakspace 18.1.5\null \nobreakspace\textup{{\textup  {(iv)}}\null }} gives $\Med_e(x,1)=x$ for every $x\in\R^n$.
Let $K\subseteq\R^n$ be compact.
Because for every $1\leq i\leq n$ the displacement $x\mapsto\abs{e_i(x_{\geq i})-x_i}$ is continuous on $K$, choose $M\geq0$ such that $\abs{e_i(x_{\geq i})-x_i}\leq M$ for every $x\in K$ and every $1\leq i\leq n$.
Since $\lim_{t\to0^+}R(t)=+\infty$, choose $\varepsilon\in(0,1]$ such that $R(t)\geq M$ for every $t\in(0,\varepsilon]$.
By \lk{section*.2228}{Lemma\nobreakspace 18.1.5\null \nobreakspace\textup{{\textup  {(iii)}}\null }}, $\Med_e(x,t)=e(x)$ for every $(x,t)\in K\times(0,\varepsilon]$.
Hence $\Med_e\in\mathcal Z_1(e)_0$ (\lk{section*.2265}{Definition\nobreakspace 18.3.2\null \nobreakspace\textup{{\textup  {(1)}}\null }}, \lk{section*.2266}{Definition\nobreakspace 18.3.2\null \nobreakspace\textup{{\textup  {(2)}}\null }}).
Finally, for every $t\in(0,1]$ and every $x\in\R^n$ with $e(x)=x$, \lk{section*.2227}{Lemma\nobreakspace 18.1.5\null \nobreakspace\textup{{\textup  {(ii)}}\null }} gives $\Med_e(x,t)=x$.
\end{proof}

\begin{lemma}[The median zoom of a product is the product of the median zooms]
\label{lem:escfam-median-zoom-products}
Let $r\geq1$, let $n_1,\ldots,n_r\geq1$ with $n=n_1+\cdots+n_r$, and for every $1\leq j\leq r$, let $e^{(j)}\colon\R^{n_j}\to\R^{n_j}$ be a PL flag embedding (\lk{definition.13.2.3}{Definition\nobreakspace 13.2.3\null }).
Put $e=e^{(1)}\times\cdots\times e^{(r)}\colon\R^n\to\R^n$.
Then for every $t\in(0,1]$ (\lk{construction.18.3.5}{Construction\nobreakspace 18.3.5\null }),
\[
  \Med_e(-,t)=\Med_{e^{(1)}}(-,t)\times\cdots\times\Med_{e^{(r)}}(-,t).
\]
\end{lemma}
\begin{proof}[prf:escfam-median-zoom-products]
For every $t\in(0,1]$, every $1\leq j\leq r$, and every coordinate index $i$ in the $j$-th block, $e_i$ depends only on the coordinates in the $j$-th block, and $R(t)$ does not depend on the dimension (\lk{construction.18.1.4}{Construction\nobreakspace 18.1.4\null }, \lk{construction.18.3.5}{Construction\nobreakspace 18.3.5\null }).
Hence $\Med_e(-,t)=\Med_{e^{(1)}}(-,t)\times\cdots\times\Med_{e^{(r)}}(-,t)$.
\end{proof}

\begin{lemma}[Agreement locus of the median zoom]
\label{lem:escfam-median-zoom-agreement}
Let $n\geq1$, $e$, $R$, and $\Med_e$ be as in \lk{construction.18.3.5}{Construction\nobreakspace 18.3.5\null }.
Then:
\begin{enumerate}[label=\textup{(\roman*)}]
  \item\ilb{item:escfam-median-zoom-agreement-general} For every $t\in(0,1]$ and every $x\in\R^n$ satisfying $\abs{e_i(x_{\geq i})-x_i}\leq R(t)$ for every $1\leq i\leq n$, we have $\Med_e(x,t)=e(x)$.
  \item\ilb{item:escfam-median-zoom-agreement-interval} Assume $n=1$, let $J=(\ell_J,r_J)=e(\R)$ with $-\infty\leq\ell_J<r_J\leq+\infty$, let $\ell_J<\alpha_0<\beta_0<r_J$ satisfy $e|_{[\alpha_0,\beta_0]}=\id_{[\alpha_0,\beta_0]}$, and let $c>0$ satisfy $c\geq r_J-\beta_0$ if $r_J<+\infty$ and $c\geq\alpha_0-\ell_J$ if $\ell_J>-\infty$.
  Then for every $t\in(0,1]$:
  \begin{enumerate}[label=\textup{(\alph*)}]
    \item if $r_J<+\infty$, then for every $y\in[\beta_0,\beta_0+R(t)-c]$, we have $\Med_e(y,t)=e(y)$;
    \item if $\ell_J>-\infty$, then for every $y\in[\alpha_0-R(t)+c,\alpha_0]$, we have $\Med_e(y,t)=e(y)$.
  \end{enumerate}
\end{enumerate}
\end{lemma}
\begin{proof}[prf:escfam-median-zoom-agreement]
\emph{Assertion~\lk{section*.2269}{\textup{{\textup  {(i)}}\null }}.}
This is \lk{section*.2228}{Lemma\nobreakspace 18.1.5\null \nobreakspace\textup{{\textup  {(iii)}}\null }} applied to $\Med_e(x,t)=\Med(e,R(t))(x)$ (\lk{construction.18.3.5}{Construction\nobreakspace 18.3.5\null }).

\emph{Assertion~\lk{section*.2270}{\textup{{\textup  {(ii)}}\null }}.}
Fix $t\in(0,1]$.
\begin{enumerate}[label=\textup{(\alph*)}]
  \item Assume $r_J<+\infty$ and let $y\in[\beta_0,\beta_0+R(t)-c]$, which requires $R(t)\geq c$.
  Since $e\colon\R\xrightarrow{\cong}(\ell_J,r_J)$ is strictly increasing with $e(\beta_0)=\beta_0$, we have $\beta_0\leq e(y)<r_J$.
  If $e(y)\geq y$, then $0\leq e(y)-y<r_J-\beta_0\leq c\leq R(t)$.
  If $e(y)<y$, then $0<y-e(y)\leq y-\beta_0\leq R(t)-c<R(t)$.
  Thus $\abs{e(y)-y}\leq R(t)$, so~\lk{section*.2269}{\textup{{\textup  {(i)}}\null }} gives $\Med_e(y,t)=e(y)$.
  \item Assume $\ell_J>-\infty$ and let $y\in[\alpha_0-R(t)+c,\alpha_0]$.
  Define $\bar e\colon\R\to\R$ by $\bar e(z)=-e(-z)$ for every $z\in\R$.
  Then $\bar e$ is a PL flag embedding with image $(-r_J,-\ell_J)$ and $\bar e|_{[-\beta_0,-\alpha_0]}=\id_{[-\beta_0,-\alpha_0]}$, and for every $z\in\R$ we have $\Med_{\bar e}(z,t)=-\Med_e(-z,t)$.
  Since $-y\in[-\alpha_0,-\alpha_0+R(t)-c]$ and $(-\ell_J)-(-\alpha_0)=\alpha_0-\ell_J\leq c$, applying case~\textup{(a)} to $\bar e$ at $z=-y$ gives $\Med_{\bar e}(-y,t)=\bar e(-y)$, hence $\Med_e(y,t)=e(y)$.\qedhere
\end{enumerate}
\end{proof}

\begin{lemma}[Existence and contractibility of zoom parameters]
\label{lem:escfam-zoom-contractible}
Let $n\geq1$ and let $e\colon\R^n\to\R^n$ be a PL flag embedding (\lk{definition.13.2.3}{Definition\nobreakspace 13.2.3\null }).
Use \lk{definition.18.3.2}{Definition\nobreakspace 18.3.2\null } and the median zoom $\Med_e\in\mathcal Z_1(e)_0$ (\lk{construction.18.3.5}{Construction\nobreakspace 18.3.5\null }, \lk{lemma.18.3.6}{Lemma\nobreakspace 18.3.6\null }).
\begin{enumerate}[label=\textup{(\roman*)}]
  \item\ilb{item:escfam-zoom-contractible-isomorphisms} Under fibrewise composition, $\mathcal Z(\id_{\R^n})$ is a simplicial group and $\mathcal Z_1(\id_{\R^n})\subseteq\mathcal Z(\id_{\R^n})$ is a simplicial subgroup.
  The maps $h\mapsto\Med_e\circ h$, given for $p\geq0$, $h\in\mathcal Z(\id_{\R^n})_p$, and $(x,t,s)\in\R^n\times(0,1]\times\Delta^p$ by
  \[
    (\Med_e\circ h)(x,t,s)=\Med_e\bigl(h(x,t,s),\,t\bigr),
  \]
  form an isomorphism of simplicial sets $\mathcal Z(\id_{\R^n})\xrightarrow{\cong}\mathcal Z(e)$ restricting to an isomorphism $\mathcal Z_1(\id_{\R^n})\xrightarrow{\cong}\mathcal Z_1(e)$.
  \item\ilb{item:escfam-zoom-contractible-contractibility} The simplicial sets $\mathcal Z(e)$ and $\mathcal Z_1(e)$ are nonempty contractible Kan complexes.
\end{enumerate}
\end{lemma}
\begin{proof}[prf:escfam-zoom-contractible]
\emph{Assertion~\lk{section*.2272}{\textup{{\textup  {(i)}}\null }}.}
Fix $p\geq0$; for every map $f\colon\R^n\times(0,1]\times\Delta^p\to\R^n$ and every $(t,s)\in(0,1]\times\Delta^p$, write $f_{t,s}=f(-,t,s)$ (\lk{section*.2265}{Definition\nobreakspace 18.3.2\null \nobreakspace\textup{{\textup  {(1)}}\null }}).
Let $h_1,h_2\in\mathcal Z(\id_{\R^n})_p$.
By \lk{corollary.13.2.8}{Corollary\nobreakspace 13.2.8\null }, the fibrewise composite $(x,t,s)\mapsto(h_1(h_2(x,t,s),t,s),t,s)$ and the fibrewise inverse $(x,t,s)\mapsto((h_1)_{t,s}^{-1}(x),t,s)$ are PL flag homeomorphisms of $\R^n\times(0,1]\times\Delta^p$ over $(0,1]\times\Delta^p$.
For every compact subset $K\subseteq\R^n$, choose $\varepsilon\in(0,1]$ such that, for every $(t,s)\in(0,\varepsilon]\times\Delta^p$, $(h_1)_{t,s}|_K=\id_K$ and $(h_2)_{t,s}|_K=\id_K$.
Then for every $(t,s)\in(0,\varepsilon]\times\Delta^p$, we have $((h_1)_{t,s}\circ(h_2)_{t,s})|_K=\id_K$, and because $(h_1)_{t,s}$ is a bijection fixing $K$ pointwise, $(h_1)_{t,s}^{-1}|_K=\id_K$.
These operations commute with pullback along affine maps of simplices, so $\mathcal Z(\id_{\R^n})$ is a simplicial group.
If moreover $h_1,h_2\in\mathcal Z_1(\id_{\R^n})_p$, then for every $s\in\Delta^p$ we have $(h_1)_{1,s}=(h_2)_{1,s}=\id_{\R^n}$, hence $(h_1)_{1,s}\circ(h_2)_{1,s}=(h_1)_{1,s}^{-1}=\id_{\R^n}$; thus $\mathcal Z_1(\id_{\R^n})\subseteq\mathcal Z(\id_{\R^n})$ is a simplicial subgroup.

Write $\Med_{e,t}=\Med_e(-,t)$ for every $t\in(0,1]$.
Let $h\in\mathcal Z(\id_{\R^n})_p$.
By \lk{corollary.13.2.8}{Corollary\nobreakspace 13.2.8\null }, $(x,t,s)\mapsto(\Med_e(h(x,t,s),t),t,s)$ is a PL flag homeomorphism over $(0,1]\times\Delta^p$.
For every compact subset $K\subseteq\R^n$, choose $\varepsilon\in(0,1]$ such that, for every $(t,s)\in(0,\varepsilon]\times\Delta^p$, $h_{t,s}|_K=\id_K$ and $\Med_{e,t}|_K=e|_K$; then $(\Med_{e,t}\circ h_{t,s})|_K=e|_K$, so $\Med_e\circ h\in\mathcal Z(e)_p$.
Conversely, let $\varphi\in\mathcal Z(e)_p$, and define $g\colon\R^n\times(0,1]\times\Delta^p\to\R^n$ by $g(x,t,s)=\Med_{e,t}^{-1}(\varphi(x,t,s))$.
Then $(x,t,s)\mapsto(g(x,t,s),t,s)$ is a PL flag homeomorphism over $(0,1]\times\Delta^p$ (\lk{lemma.13.2.7}{Lemma\nobreakspace 13.2.7\null }, \lk{corollary.13.2.8}{Corollary\nobreakspace 13.2.8\null }).
For every compact subset $K\subseteq\R^n$, choose $\varepsilon\in(0,1]$ such that, for every $(t,s)\in(0,\varepsilon]\times\Delta^p$, $\varphi_{t,s}|_K=e|_K=\Med_{e,t}|_K$; by bijectivity of $\Med_{e,t}$, we obtain $g_{t,s}|_K=\id_K$, so $g\in\mathcal Z(\id_{\R^n})_p$.
These mutually inverse assignments commute with pullback along affine maps of simplices and therefore define an isomorphism $\mathcal Z(\id_{\R^n})\xrightarrow{\cong}\mathcal Z(e)$.
Since $\Med_{e,1}=\id_{\R^n}$, for every $s\in\Delta^p$ we have $(\Med_e\circ h)_{1,s}=h_{1,s}$, so $\Med_e\circ h\in\mathcal Z_1(e)_p$ if and only if $h\in\mathcal Z_1(\id_{\R^n})_p$.
Hence the isomorphism restricts to $\mathcal Z_1(\id_{\R^n})\xrightarrow{\cong}\mathcal Z_1(e)$.

\emph{Assertion~\lk{section*.2273}{\textup{{\textup  {(ii)}}\null }}.}
By~\lk{section*.2272}{\textup{{\textup  {(i)}}\null }}, it suffices to prove that $\mathcal Z(\id_{\R^n})$ and $\mathcal Z_1(\id_{\R^n})$ are nonempty contractible Kan complexes.
Via $h\mapsto\bigl((x,t,s)\mapsto(h(x,t,s),t,s)\bigr)$, both identify with simplicial subgroups of the simplicial group of PL flag homeomorphisms of $\R^n\times(0,1]\times\Delta^\bullet$ over $(0,1]\times\Delta^\bullet$.
Fix $p\geq0$, $h\in\mathcal Z(\id_{\R^n})_p$, and $\alpha\in(\Delta^1)_p$, and put $F=\operatorname{Clamp}(h,\abs{\alpha}\circ\pr_{\Delta^p})$ on $\R^n\times(0,1]\times\Delta^p$ (\lk{construction.18.1.6}{Construction\nobreakspace 18.1.6\null }).
By \lk{section*.2231}{Lemma\nobreakspace 18.1.7\null \nobreakspace\textup{{\textup  {(i)}}\null }}, $(x,t,s)\mapsto(F(x,t,s),t,s)$ is a PL flag homeomorphism over $(0,1]\times\Delta^p$.
For every compact subset $K\subseteq\R^n$, choose $\varepsilon\in(0,1]$ such that $h(x,t,s)=x$ for every $(x,t,s)\in K\times(0,\varepsilon]\times\Delta^p$; then \lk{section*.2232}{Lemma\nobreakspace 18.1.7\null \nobreakspace\textup{{\textup  {(ii)}}\null }} gives $F(x,t,s)=x$ for every $(x,t,s)\in K\times(0,\varepsilon]\times\Delta^p$.
Hence $F\in\mathcal Z(\id_{\R^n})_p$.
If moreover $h\in\mathcal Z_1(\id_{\R^n})_p$, then $h(x,1,s)=x$ for every $(x,s)\in\R^n\times\Delta^p$, so \lk{section*.2232}{Lemma\nobreakspace 18.1.7\null \nobreakspace\textup{{\textup  {(ii)}}\null }} gives $F(x,1,s)=x$ for every $(x,s)\in\R^n\times\Delta^p$, whence $F\in\mathcal Z_1(\id_{\R^n})_p$.
Applying \lk{lemma.18.1.8}{Lemma\nobreakspace 18.1.8\null } with $Q=(0,1]$ shows that $\mathcal Z(\id_{\R^n})\to\Delta^0$ and $\mathcal Z_1(\id_{\R^n})\to\Delta^0$ are trivial Kan fibrations.
Hence $\mathcal Z(\id_{\R^n})$ and $\mathcal Z_1(\id_{\R^n})$ are nonempty contractible Kan complexes.
\end{proof}

\begin{lemma}[Zoom families are escape families]
\label{lem:escfam-zoom-families}
Let $n\geq0$, let $Y\in\Past^+(\FlagR{n})$, and let $e\colon\R^n\to\R^n$ be a PL flag embedding such that $e^*Y\in\Past^+(\FlagR{n})$.
For $\varphi\in\mathcal Z(e)_p$ (\lk{definition.18.3.2}{Definition\nobreakspace 18.3.2\null }), let $Z(e,\varphi)=\Phi_\varphi^*(Y;\Omega_e)$ be the zoom family of \lk{construction.18.3.3}{Construction\nobreakspace 18.3.3\null } and \lk{convention.18.3.4}{Convention\nobreakspace 18.3.4\null }.
\begin{enumerate}[label=\textup{(\roman*)}]
  \item\ilb{item:escfam-zoom-families-maps-admissible-escape} For every $p\geq0$ and every $\varphi\in\mathcal Z(e)_p$, when $n\geq1$ the map $\Phi_\varphi\colon\R^n\times\DSt{1}\times\Delta^p\to\Omega_e$ is a PL flag isomorphism over $\DSt{1}\times\Delta^p$ onto $\Omega_e$; for every $n\geq0$, the zoom family $Z(e,\varphi)$ belongs to $\Past^+(\FlagR{n}\times\DSt{1}\times\Delta^p)$, with component-refined fibres $e^*Y$ over $\{e_0\}\times\Delta^p$ and $\varphi_{t,s}^*Y$ over $(t,s)$ for $t\in(0,1]$.
  \item\ilb{item:escfam-zoom-families-simplicial-assignment} The assignment $\varphi\mapsto Z(e,\varphi)$ is a map of simplicial sets
  \[
    \mathcal Z(e)\longrightarrow\Past^+(\FlagR{n}\times\DSt{1}\times\Delta^\bullet)
  \]
  mapping $\mathcal Z_1(e)$ into the simplicial subset $\Past^+(\FlagR{n}\times\DSt{1}\times\Delta^\bullet)_{e^*Y,Y}$ of escape families $E$ with $i_{(e_0,s)}^*E=e^*Y$ and $i_{(e_1,s)}^*E=Y$ for every $s\in\Delta^p$.
\end{enumerate}
\end{lemma}
\begin{proof}[prf:escfam-zoom-families]
For $n=0$, both claims follow from \lk{convention.18.3.4}{Convention\nobreakspace 18.3.4\null }; assume $n\geq1$.

\emph{Assertion~\lk{section*.2275}{\textup{{\textup  {(i)}}\null }}.}
The map $\Phi_\varphi$ is PL on $\{t>0\}$ (\lk{section*.2265}{Definition\nobreakspace 18.3.2\null \nobreakspace\textup{{\textup  {(1)}}\null }}).
At every point $(x_0,0,s_0)$, choose $C=[-m,m]^n$ with $x_0\in\operatorname{int}(C)$ and $\varepsilon\in(0,1]$ such that $\varphi_{t,s}|_C=e|_C$ for every $t\in(0,\varepsilon]$ and every $s\in\Delta^p$.
On the open neighbourhood $\operatorname{int}(C)\times[0,\varepsilon)\times\Delta^p$, we have $\Phi_\varphi(x,t,s)=(e(x),t,s)$, which is PL (\lk{lemma.11.1.23}{Lemma\nobreakspace 11.1.23\null }, \lk{definition.11.1.16}{Definition\nobreakspace 11.1.16\null }); hence $\Phi_\varphi$ is continuous and PL everywhere (\lk{section*.1265}{Lemma\nobreakspace 11.1.38\null \nobreakspace\textup{{\textup  {(i)}}\null }}).
Since $e$ is a PL flag embedding and each slice $\varphi_{t,s}$ of a PL flag homeomorphism over $(0,1]\times\Delta^p$ is a PL flag homeomorphism of $\R^n$ (\lk{definition.13.2.3}{Definition\nobreakspace 13.2.3\null }), $\Phi_\varphi$ is a PL flag isomorphism onto $\Omega_e$ (\lk{lemma.13.2.7}{Lemma\nobreakspace 13.2.7\null }).
Its component pullbacks are $e^*Y$ over $t=0$, flag-compact by hypothesis, and $\varphi_{t,s}^*Y$ for $t>0$, flag-compact by \lk{lemma.18.1.15}{Lemma\nobreakspace 18.1.15\null }.
Applying \lk{lemma.18.1.17}{Lemma\nobreakspace 18.1.17\null } with $U_0=e(\R^n)$ and $U_1=\R^n$ shows that $Z(e,\varphi)=\Phi_\varphi^*(Y;\Omega_e)\in\Past^+(\FlagR{n}\times\DSt{1}\times\Delta^p)$ with the stated fibres.

\emph{Assertion~\lk{section*.2276}{\textup{{\textup  {(ii)}}\null }}.}
For every monotone map $\alpha\colon[q]\to[p]$ and $g=\id_{\DSt{1}}\times\abs{\alpha}$, the identity $(\id_{\R^n}\times g)\circ\Phi_{\alpha^*\varphi}=\Phi_\varphi\circ(\id_{\R^n}\times g)$ and connectedness of each $\Row_j^1\times\Delta^q$ give $g^*Z(e,\varphi)=Z(e,\alpha^*\varphi)$ (\lk{lemma.13.3.3}{Lemma\nobreakspace 13.3.3\null }\lk{section*.1381}{\textup{{\textup  {(i)}}\null }}, \lk{section*.1384}{\textup{{\textup  {(iv)}}\null }}).
When $\varphi\in\mathcal Z_1(e)_p$, the identity $\varphi_{1,s}=\id_{\R^n}$ yields fibre $Y$ over $\{e_1\}\times\Delta^p$, so $Z(e,\varphi)\in\Past^+(\FlagR{n}\times\DSt{1}\times\Delta^p)_{e^*Y,Y}$.
\end{proof}

\begin{remark}[Examples satisfying the zoom-family hypotheses]
\label{rem:escfam-zoom-families-examples}
The hypotheses of \lk{lemma.18.3.10}{Lemma\nobreakspace 18.3.10\null } hold when $Y\in\Past(\FlagR{n})$ and $e$ is an admissible PL flag chart of $Y$ (\lk{definition.18.3.1}{Definition\nobreakspace 18.3.1\null }, \lk{theorem.13.10.4}{Theorem\nobreakspace 13.10.4\null }), and when $Y\in\Past^+(\FlagR{n})$ and $e$ is a PL flag homeomorphism of $\R^n$ (\lk{lemma.18.1.15}{Lemma\nobreakspace 18.1.15\null }).
\end{remark}

\section[Foundations of escaping pasting diagrams]{Foundations of escape families and escaping pasting diagrams}\label{sec:escfam-foundations}

For every $k\geq0$, the simplicial set $\Past^+(\FlagR{n}\times\DSt{k}\times\Delta^\bullet)$ is a Kan complex with realization $\PastR[+]{n}_k$ (\lk{theorem.18.4.2}{Theorem\nobreakspace 18.4.2\null }).
Zooms define the inert morphisms of $\PastR[+]{n}$ (\lk{definition.18.4.5}{Definition\nobreakspace 18.4.5\null }).

\begin{lemma}[Horn fillers for escape families]
\label{lem:escfam-horn-retraction}
Let $n,k\geq0$, $p\geq1$, and $0\leq i\leq p$, let $K=\abs{\Lambda_i^p}$, and let $R\colon\Delta^p\to K$ be the PL horn retraction of \lk{construction.13.11.3}{Construction\nobreakspace 13.11.3\null }.
For every horn $E_K\colon\Lambda_i^p\to\Past^+(\FlagR{n}\times\DSt{k}\times\Delta^\bullet)$, viewed as a partition of $\R^n\times\DSt{k}\times K$, the component pullback $E^R=(\id_{\R^n\times\DSt{k}}\times R)^*E_K$ belongs to $\Past^+(\FlagR{n}\times\DSt{k}\times\Delta^p)$ and extends $E_K$.
For every injective monotone map $\delta\colon[\ell]\to[k]$, the directed face $\alpha=\abs{\delta}\colon\DSt{\ell}\to\DSt{k}$ (\lk{lemma.11.4.9}{Lemma\nobreakspace 11.4.9\null }) satisfies
\[
  (\id_{\R^n}\times\alpha\times\id_{\Delta^p})^*E^R=\bigl((\id_{\R^n}\times\alpha\times\id_K)^*E_K\bigr)^R.
\]
\end{lemma}
\begin{proof}[prf:escfam-horn-retraction]
For $n=0$, $E^R=\DSt{k}\times\Delta^p$; assume $n\geq1$.
For every $0\leq j\leq p$ with $j\neq i$, let $F_j\subseteq\Delta^p$ be the $j$-th facet, and let $E_{F_j}\in\Past^+(\FlagR{n}\times\DSt{k}\times F_j)$ be the restriction of $E_K$ to it.
The restriction $E_*=E_{F_j}|_{\R^n\times\DSt{k}\times\{e_i\}}$ is the same for every $j\neq i$, and $E_*\in\Past^+(\FlagR{n}\times\DSt{k})$ (\lk{section*.1552}{Theorem\nobreakspace 13.9.1\null \nobreakspace\textup{{\textup  {(iii)}}\null }}).
By \lk{theorem.18.2.6}{Theorem\nobreakspace 18.2.6\null }, each $E_{F_j}$ admits a stratified PL isomorphism $G_j\colon E_*\times F_j\xrightarrow{\cong}E_{F_j}$ over $\DSt{k}\times F_j$ equal to $\id_{E_*}$ over $e_i$.
Applying \lk{lemma.13.11.6}{Lemma\nobreakspace 13.11.6\null } and \lk{lemma.13.11.8}{Lemma\nobreakspace 13.11.8\null } with $(M,M^\circ)=(\R^n,\R^n)$ and $r=0$ shows that $E^R$ is a flagged-stratified family over $\DSt{k}\times\Delta^p$ extending $E_K$, that for every $(t,q)\in\DSt{k}\times\Delta^p$ the fibre $i_{(t,q)}^*E^R=i_{(t,R(q))}^*E_K$ is flag-compact, and that for every directed face $\alpha\colon\DSt{\ell}\to\DSt{k}$, $(\id_{\R^n}\times\alpha\times\id_{\Delta^p})^*E^R=((\id_{\R^n}\times\alpha\times\id_K)^*E_K)^R$.

Fix $0\leq m\leq k$, put $S_m=\Row_m^k\times\Delta^p$, fix $0\leq d\leq n-1$, and let $C\subseteq\R^d\times S_m$ be compact.
For each $0\leq j\leq p$ with $j\neq i$, the subsets $C_j=C\cap(\R^d\times\Row_m^k\times R^{-1}(F_j))$ and $C'_j=(\id_{\R^d\times\Row_m^k}\times R)(C_j)\subseteq\R^d\times\Row_m^k\times F_j$ are compact (\lk{lemma.13.11.4}{Lemma\nobreakspace 13.11.4\null }), and by \lk{section*.1507}{Definition\nobreakspace 13.6.4\null \nobreakspace\textup{{\textup  {(2)}}\null }} the subset
\[
  M_j=(E_{F_j})_{\Row_m^k\times F_j}^{\leq d}\cap(\last_d,\pr_{\Row_m^k\times F_j})^{-1}(C'_j)
\]
is compact.
For each $j\neq i$, by \lk{lemma.18.1.19}{Lemma\nobreakspace 18.1.19\null } and the fibre formula $i_{(t,q)}^*E^R=i_{(t,R(q))}^*E_{F_j}$ on $R^{-1}(F_j)$, every $(x,t,q)\in(E^R)_{S_m}^{\leq d}\cap(\last_d,\pr_{S_m})^{-1}(C_j)$ satisfies $(x,t,R(q))\in M_j$.
Hence for each $j\neq i$, the set $(E^R)_{S_m}^{\leq d}\cap(\last_d,\pr_{S_m})^{-1}(C_j)$ is closed (\lk{lemma.13.4.46}{Lemma\nobreakspace 13.4.46\null }) in the compact product $\pr_{\R^n\times\Row_m^k}(M_j)\times\pr_{\Delta^p}(C_j)$ and therefore compact.
Taking the finite union over $j\neq i$, the preimage $(E^R)_{S_m}^{\leq d}\cap(\last_d,\pr_{S_m})^{-1}(C)$ is compact.
Thus $E^R\in\Past^+(\FlagR{n}\times\DSt{k}\times\Delta^p)$ by \lk{definition.13.6.4}{Definition\nobreakspace 13.6.4\null }.
In particular, if $E_K$ is constant along a directed face $\alpha$ with value $E'$ (\lk{definition.13.11.1}{Definition\nobreakspace 13.11.1\null }), then so is $E^R$.
\end{proof}

\begin{theorem}[{Escape families form Kan complexes with realizations $\PastR[+]{n}_k$}]
\label{thm:escfam-foundations}
Let $n\geq0$.
\begin{enumerate}[label=\textup{(\roman*)}]
  \item\ilb{item:escfam-foundations-kan-property} For every $k\geq0$, the simplicial set $\Past^+(\FlagR{n}\times\DSt{k}\times\Delta^\bullet)$ is a Kan complex.
  \item\ilb{item:escfam-foundations-base-change} For every stratified PL map $g\colon\DSt{\ell}\times P'\to\DSt{k}\times P$ (\lk{definition.13.3.1}{Definition\nobreakspace 13.3.1\null }) and every $E\in\Past^+(\FlagR{n}\times\DSt{k}\times P)$, the base change $g^*E$ belongs to $\Past^+(\FlagR{n}\times\DSt{\ell}\times P')$.
  \item\ilb{item:escfam-foundations-simplicial-space} The realization $\PastR[+]{n}$ (\lk{definition.13.9.5}{Definition\nobreakspace 13.9.5\null }) is a simplicial space, and the inclusions of \lk{theorem.18.1.1}{Theorem\nobreakspace 18.1.1\null } define a map of simplicial spaces $\PastR{n}\to\PastR[+]{n}$.
\end{enumerate}
\end{theorem}
\begin{proof}[prf:escfam-foundations]
Assertion~\lk{section*.2279}{\textup{{\textup  {(i)}}\null }} is \lk{lemma.18.4.1}{Lemma\nobreakspace 18.4.1\null }.
Assertion~\lk{section*.2280}{\textup{{\textup  {(ii)}}\null }} is \lk{section*.1552}{Theorem\nobreakspace 13.9.1\null \nobreakspace\textup{{\textup  {(iii)}}\null }}.
In particular, for monotone maps $\alpha\colon[\ell]\to[k]$ and $\sigma\colon[p']\to[p]$, the identity $\max\circ\abs{\alpha}=\alpha\circ\max$ (\lk{lemma.11.4.9}{Lemma\nobreakspace 11.4.9\null }) shows that $\abs{\alpha}\times\abs{\sigma}$ is a stratified PL map sending each row $\Row_j^\ell\times\Delta^{p'}$ into $\Row_{\alpha(j)}^k\times\Delta^p$.
For every weakly decreasing weight tuple $1=\lambda_0\geq\lambda_1\geq\cdots\geq\lambda_k>0$, the sequential rescaling
\[
  \DSt{k}\times P\times[0,1]\longrightarrow\DSt{k}\times P,
  \qquad
  (t,u,s)\longmapsto\bigl(b_{\lambda,s}(t),u\bigr)
\]
(\lk{construction.13.5.14}{Construction\nobreakspace 13.5.14\null }, \lk{lemma.13.5.15}{Lemma\nobreakspace 13.5.15\null }) sends each row $\Row_m^k\times P\times[0,1]$ into $\Row_m^k\times P$ (\lk{section*.1495}{Lemma\nobreakspace 13.5.15\null \nobreakspace\textup{{\textup  {(i)}}\null }}).
Hence base change along both maps preserves escape families.
For assertion~\lk{section*.2281}{\textup{{\textup  {(iii)}}\null }}, \lk{construction.13.9.2}{Construction\nobreakspace 13.9.2\null }, \lk{section*.1384}{Lemma\nobreakspace 13.3.3\null \nobreakspace\textup{{\textup  {(iv)}}\null }}, and \lk{theorem.18.1.1}{Theorem\nobreakspace 18.1.1\null } yield a map of bisimplicial sets $\Past(\FlagR{n}\times\DSt{\bullet}\times\Delta^\bullet)\to\Past^+(\FlagR{n}\times\DSt{\bullet}\times\Delta^\bullet)$, whose realization in the polytope direction is a map of simplicial spaces $\PastR{n}\to\PastR[+]{n}$ (\lk{definition.13.9.5}{Definition\nobreakspace 13.9.5\null }).
\end{proof}

\begin{definition}[Escaping pasting diagrams]
\label{def:escfam-escaping-diagrams}
Let $n\geq0$.
The simplicial space $\PastR[+]{n}$ of \lk{definition.13.9.5}{Definition\nobreakspace 13.9.5\null } and \lk{theorem.18.4.2}{Theorem\nobreakspace 18.4.2\null } is the simplicial space of \emph{escaping pasting diagrams} on $\FlagR{n}$.
\end{definition}

\begin{definition}[Zooms]
\label{def:escfam-zoom}
Let $n\geq0$, let $Y\in\Past(\FlagR{n})$, let $e$ be an admissible PL flag chart of $Y$ (\lk{definition.18.3.1}{Definition\nobreakspace 18.3.1\null }, \lk{convention.18.3.4}{Convention\nobreakspace 18.3.4\null }), and let $\varphi\in\mathcal Z_1(e)_0$ (\lk{section*.2266}{Definition\nobreakspace 18.3.2\null \nobreakspace\textup{{\textup  {(2)}}\null }}).
The \emph{zoom}
\[
  Z(e,\varphi)\colon e^*Y\to Y
\]
is the $1$-simplex $Z(e,\varphi)\in\Past^+(\FlagR{n}\times\DSt{1})$ of \lk{construction.18.3.3}{Construction\nobreakspace 18.3.3\null } and \lk{section*.2276}{Lemma\nobreakspace 18.3.10\null \nobreakspace\textup{{\textup  {(ii)}}\null }}.
\end{definition}

\begin{definition}[Active and inert morphisms]
\label{def:escfam-active-inert}
Let $n\geq0$.
A morphism of $\PastR[+]{n}$, that is, a point of $\PastR[+]{n}_1$, is:
\begin{enumerate}[label=\textup{(\arabic*)}]
  \item\ilb{item:escfam-active-inert-active} \emph{active} if it lies in a path component of $\PastR[+]{n}_1$ meeting the image of $\PastR{n}_1\to\PastR[+]{n}_1$ (\lk{section*.2281}{Theorem\nobreakspace 18.4.2\null \nobreakspace\textup{{\textup  {(iii)}}\null }});
  \item\ilb{item:escfam-active-inert-inert} \emph{inert} if it lies in the same path component of $\PastR[+]{n}_1$ as a zoom $Z(e,\varphi)$ (\lk{definition.18.4.4}{Definition\nobreakspace 18.4.4\null }) for some $Y\in\Past(\FlagR{n})$, some admissible PL flag chart $e$ of $Y$, and some $\varphi\in\mathcal Z_1(e)_0$.
\end{enumerate}
Write $(\PastR[+]{n})_1^{\Act}\subseteq\PastR[+]{n}_1$ and $(\PastR[+]{n})_1^{\Inert}\subseteq\PastR[+]{n}_1$ for the subspaces of active and inert morphisms.
For a complete Segal space $\mathcal C$ equipped with an orthogonal factorization system $(L,R)$ and $S\in\{L,R\}$, write $\mathcal C^S$ for the wide subcategory of $\mathcal C$ whose morphisms belong to $S$; in particular, when $(\Act,\Inert)$ forms an orthogonal factorization system on $\PastR[+]{n}$, write $(\PastR[+]{n})^{\Act}$ and $(\PastR[+]{n})^{\Inert}$ for the wide subcategories of active and inert morphisms.
\end{definition}

\begin{lemma}[PL flag homeomorphism action on escape families]
\label{lem:escfam-flag-homeo-action}
Let $n\geq1$.
\begin{enumerate}[label=\textup{(\roman*)}]
  \item\ilb{item:escfam-flag-homeo-action-strict} The assignment $(\varphi,E)\mapsto(\varphi\times\id_{\DSt{k}})^*E$ defines a strict right action of the simplicial group $\FlHomeo_n$ (\lk{definition.18.1.3}{Definition\nobreakspace 18.1.3\null }) on the bisimplicial set $([k],[p])\mapsto\Past^+(\FlagR{n}\times\DSt{k}\times\Delta^p)$.
  \item\ilb{item:escfam-flag-homeo-action-realized} Its external realization
  \[
    a\colon\abs{\FlHomeo_n}\times\PastR[+]{n}\longrightarrow\PastR[+]{n}
  \]
  is homotopic to $\pr_2$ in $\Fun(\Delta^{\op},\Spa)$.
\end{enumerate}
\end{lemma}
\begin{proof}[prf:escfam-flag-homeo-action]
\emph{Assertion~\lk{section*.2285}{\textup{{\textup  {(i)}}\null }}.}
For $\varphi\in(\FlHomeo_n)_p$, write $\varphi\times\id_{\DSt{k}}$ as the PL flag homeomorphism $H_\varphi(x,t,s)=(\varphi_s(x),t,s)$ over $B=\DSt{k}\times\Delta^p$.
Pullback along $H_\varphi$ preserves $\Past^+(\FlagR{n}\times B)$ (\lk{lemma.18.1.15}{Lemma\nobreakspace 18.1.15\null }).
Since $H_\varphi\circ H_\chi=H_{\varphi\circ\chi}$, we have $H_\chi^*H_\varphi^*=H_{\varphi\circ\chi}^*$ for all $\varphi,\chi\in(\FlHomeo_n)_p$ (\lk{section*.1381}{Lemma\nobreakspace 13.3.3\null \nobreakspace\textup{{\textup  {(i)}}\null }}).
Let $\alpha\colon[\ell]\to[k]$ and $\beta\colon[p']\to[p]$ be monotone maps, and put $F=\id_{\R^n}\times\abs{\alpha}\times\abs{\beta}$ (\lk{construction.13.9.2}{Construction\nobreakspace 13.9.2\null }).
Then $H_\varphi\circ F=F\circ H_{\beta^*\varphi}$, so $F^*H_\varphi^*E=H_{\beta^*\varphi}^*F^*E$ over every row of $\DSt{\ell}\times\Delta^{p'}$ (\lk{definition.13.3.2}{Definition\nobreakspace 13.3.2\null }, \lk{section*.1381}{Lemma\nobreakspace 13.3.3\null \nobreakspace\textup{{\textup  {(i)}}\null }}), and $F^*E$ is an escape family (\lk{section*.2280}{Theorem\nobreakspace 18.4.2\null \nobreakspace\textup{{\textup  {(ii)}}\null }}).
Hence $(\varphi,E)\mapsto(\varphi\times\id_{\DSt{k}})^*E$ defines a strict right action of $\FlHomeo_n$ on $([k],[p])\mapsto\Past^+(\FlagR{n}\times\DSt{k}\times\Delta^p)$.

\emph{Assertion~\lk{section*.2286}{\textup{{\textup  {(ii)}}\null }}.}
Realizing externally yields $a\colon\abs{\FlHomeo_n}\times\PastR[+]{n}\to\PastR[+]{n}$ in $\Fun(\Delta^{\op},\Spa)$.
Because realization preserves finite products (\lk{proposition.A.9.8}{Proposition\nobreakspace A.9.8\null }) and $\FlHomeo_n$ is a contractible Kan complex (\lk{lemma.18.1.9}{Lemma\nobreakspace 18.1.9\null }), the inclusion $\{\id_{\R^n}\}\times\PastR[+]{n}\xrightarrow{\simeq}\abs{\FlHomeo_n}\times\PastR[+]{n}$ is an equivalence in $\Fun(\Delta^{\op},\Spa)$.
Both $a$ and $\pr_2$ restrict along this equivalence to $\id_{\PastR[+]{n}}$, so $a\simeq\pr_2$ in $\Fun(\Delta^{\op},\Spa)$.
\end{proof}

\begin{corollary}[Pullback along a PL flag homeomorphism is homotopic to the identity]
\label{cor:escfam-flag-homeo-pullback-trivial}
Let $n\geq1$, and let $g$ be a PL flag homeomorphism of $\R^n$ (\lk{definition.13.2.3}{Definition\nobreakspace 13.2.3\null }).
Then the pullback action $g^*\colon\PastR[+]{n}\to\PastR[+]{n}$ induced by $E\mapsto(g\times\id_{\DSt{k}\times\Delta^p})^*E$ is homotopic to $\id_{\PastR[+]{n}}$ in $\Fun(\Delta^{\op},\Spa)$.
\end{corollary}
\begin{proof}[prf:escfam-flag-homeo-pullback-trivial]
Viewing $g$ as a vertex of $\FlHomeo_n$ (\lk{definition.18.1.3}{Definition\nobreakspace 18.1.3\null }), restricting the homotopy $a\simeq\pr_2$ of \lk{section*.2286}{Lemma\nobreakspace 18.4.6\null \nobreakspace\textup{{\textup  {(ii)}}\null }} along $\{g\}\times\PastR[+]{n}\hookrightarrow\abs{\FlHomeo_n}\times\PastR[+]{n}$ yields $g^*\simeq\id_{\PastR[+]{n}}$ in $\Fun(\Delta^{\op},\Spa)$.
\end{proof}

\endgroup 
\begingroup 
\nn{}

\chapter{Core chains and the Escape Moduli Theorem}\label{chap:emod}

The Escape Moduli Theorem (\lk{theorem.19.7.2}{Theorem\nobreakspace 19.7.2\null }) gives an equivalence of complete Segal spaces
\[
  \mol\colon\PastR[+]{n}\xrightarrow{\ \simeq\ }\Mol_n^+
\]
extending the Compact Moduli equivalence and matching the active--inert factorization systems $(\Act,\Inert)$.
It factors through the Escape Comparison Theorem (\lk{theorem.19.6.1}{Theorem\nobreakspace 19.6.1\null }), an equivalence of complete Segal spaces $\PastR[+]{n}\xrightarrow{\simeq}\Stair(\NestR{n})$ that restricts to $\id_{\PastR{n}}$ on compact families and matches active and inert morphisms.
Core chains interpolate between escaping pasting diagrams and box staircases.
The two bridge theorems (\lk{theorem.19.3.8}{Theorem\nobreakspace 19.3.8\null }, \lk{theorem.19.4.6}{Theorem\nobreakspace 19.4.6\null }) show that both legs of the resulting semi-simplicial zigzag are equivalences.
In degree~$0$, compact and escaping diagrams have equivalent moduli, $\PastR{n}_0\xrightarrow{\simeq}\PastR[+]{n}_0$ (\lk{corollary.19.6.4}{Corollary\nobreakspace 19.6.4\null }).
For every $Y\in\PastR{n}_0$, both the maximal subgroupoid of the inert slice over $Y$ and $\Map_{\PastR[+]{n}}(\GlobeR{n}{n},Y)$ identify with $\Occ(\mol Y)$ (\lk{corollary.19.7.3}{Corollary\nobreakspace 19.7.3\null }).
The Cut Lemma (\lk{lemma.19.8.9}{Lemma\nobreakspace 19.8.9\null }) identifies $\mol\mathcal C(Y,c,\varepsilon)$ for every strong transverse cut of $Y$ with the binary composite cocone exhibiting $\mol Y\simeq\mol Y_+\circ_i\mol Y_-$.

This chapter relies on \lk{section.A.3}{Section\nobreakspace A.3\null }, \lk{section.A.4}{Section\nobreakspace A.4\null }, \lk{section.A.9}{Section\nobreakspace A.9\null }, and \lk{section.A.11}{Section\nobreakspace A.11\null } of the literature appendix.

\section{Dyadic exhaustion and collars}\label{sec:emod-dyadic-collars}

We first build the two deformations used throughout: the dyadic exhaustion onto a collared box (\lk{lemma.19.1.10}{Lemma\nobreakspace 19.1.10\null }) and the cutoff pullback that collars a box (\lk{lemma.19.1.14}{Lemma\nobreakspace 19.1.14\null }).
Combining them collars and exhausts onto a terminal box (\lk{lemma.19.1.15}{Lemma\nobreakspace 19.1.15\null }).

\begin{notation}[Cumulative heights]
\label{not:emod-conventions}
On $\DSt{k}$, we use the cumulative heights $1=T_0\geq T_1\geq\cdots\geq T_k\geq0$ (\lk{definition.13.4.1}{Definition\nobreakspace 13.4.1\null }, \lk{lemma.13.4.2}{Lemma\nobreakspace 13.4.2\null }), and write $T_{k+1}=0$ and, when $k\geq1$, $T_{>1}=(T_2,\ldots,T_k)$.
\end{notation}

\begin{construction}[Dyadic interval chart]
\label{con:emod-dyadic-interval-chart}
Fix $L<p<q<U$ in $\R$. Put $\delta_-=p-L$ and $\delta_+=U-q$.
Let $g\colon[0,\infty)\to[0,1)$ be affine on $[j,j+1]$ with $g(j)=1-2^{-j}$ for every integer $j\geq0$.
Define
\[
  h(y)=
  \left\{
  \begin{equations*}[l'l][t]
    p-\delta_-g(p-y), & y\leq p,\\
    y, & p\leq y\leq q,\\
    q+\delta_+g(y-q), & q\leq y.
  \end{equations*}
  \right.
\]
Fix $\kappa\geq 1+\max\{\delta_-,\delta_+\}$.
Let $D\colon(0,1]\to[0,\infty)$ be affine on each $[2^{-m-1},2^{-m}]$ with $D(2^{-m})=m$ for every integer $m\geq0$.
Put $r=\kappa D$ and define
\[
  \psi(y,w)=
  \left\{
  \begin{equations*}[l'l][t]
    \max\{y-r(w),\min\{h(y),y+r(w)\}\}, & 0<w\leq1,\\
    h(y), & w=0.
  \end{equations*}
  \right.
\]
\end{construction}

\begin{lemma}[Dyadic interval chart estimates]
\label{lem:emod-dyadic-interval-chart}
Use the fixed data of \lk{construction.19.1.2}{Construction\nobreakspace 19.1.2\null }.
For each integer $M\geq0$, put $I_M=[p-M,q+M]$ and $J_M=[L+\delta_-2^{-M},U-\delta_+2^{-M}]$.
\begin{enumerate}[label=\textup{(\roman*)}]
  \item\ilb{item:emod-dyadic-interval-chart-homeomorphism}
  The map $(y,w)\mapsto(\psi(y,w),w)$ is a locally finite PL homeomorphism onto
  \[
    (\R\times(0,1])\cup((L,U)\times\{0\}).
  \]
  Each $\psi(-,w)$ is strictly increasing and has positive slopes.
  Its value at $w=1$ is the identity and it fixes $[p,q]$ for all $w$.
  \item\ilb{item:emod-dyadic-interval-chart-estimates}
  We have $\abs{h(y)-y}\leq\kappa\,\operatorname{dist}(y,[p,q])$, and for $w>0$ we have $\abs{\psi(y,w)-y}\leq r(w)$.
  If $0\leq w\leq2^{-M}$, then $\psi(-,w)$ restricts to $h\colon I_M\xrightarrow{\cong}J_M$, and its inverse restricts to $h^{-1}$ on $J_M$.
  For $0<w\leq1$,
  \[
    \psi(p-D(w),w)=h(p-D(w))\in(L,p],
    \qquad
    \psi(q+D(w),w)=h(q+D(w))\in[q,U).
  \]
  \item\ilb{item:emod-dyadic-interval-chart-clamps}
  For every closed interval $J\subseteq[p,q]$ of positive length and every $w\in[0,1]$, $\clamp_J\circ\psi(-,w)=\clamp_J$.
  If $\delta_-,\delta_+\leq1$, then each $\psi(-,w)$ is $1$-Lipschitz, with $\psi(y,w)\leq y$ for $y\geq q$ and $\psi(y,w)\geq y$ for $y\leq p$.
  In this case every slope of $h^{-1}$ is at least $1$, and $h^{-1}(z)-z$ extends to a nondecreasing continuous function $\R\to[-\infty,\infty]$ by assigning $-\infty$ for $z\leq L$ and $+\infty$ for $z\geq U$.
\end{enumerate}
\end{lemma}
\begin{proof}[prf:emod-dyadic-interval-chart]
On the two tails the slopes of $h$ are respectively $\delta_-2^{-j-1}$ and $\delta_+2^{-j-1}$ on the $j$th unit intervals out from $p$ and $q$.
The slope on the core is $1$, and the limiting values at the two ends are $L$ and $U$.
Thus $h$ is an increasing locally finite PL homeomorphism $\R\to(L,U)$.

For $y\geq q$ we have $q\leq h(y)\leq q+\frac{\delta_+}{2}(y-q)$.
For $y\leq p$ we have $p-\frac{\delta_-}{2}(p-y)\leq h(y)\leq p$.
These inequalities give the estimate for $h$ in assertion~\lk{section*.2290}{\textup{{\textup  {(ii)}}\null }}.
The defining maximum and minimum give the estimate for $\psi$ when $w>0$.
The same formula gives $\psi(y,w)=h(y)$ whenever $\abs{h(y)-y}\leq r(w)$.
Since $D(w)\geq M$ when $0<w\leq2^{-M}$, this equality holds throughout $I_M$ for such $w$.
The breakpoint values of $h$ give $h(I_M)=J_M$.
For $y=p-D(w)$ or $y=q+D(w)$, the distance to the core is $D(w)$, so equality with $h$ also holds at these two points.
This proves the estimates and the two moving endpoint formulas.

For every $w>0$, the three functions $y-r(w)$, $h(y)$, and $y+r(w)$ are continuous and strictly increasing in $y$.
Their indicated minimum and maximum remain strictly increasing, with positive slope wherever affine.
The displacement bound implies that $\psi(-,w)$ has limits $-\infty$ and $+\infty$, so it is a bijection of $\R$.
Let $\widetilde h^{-1}(z)=h^{-1}(z)$ on $(L,U)$, with values $-\infty$ on $(-\infty,L]$ and $+\infty$ on $[U,\infty)$.
For $w>0$, the threshold condition $\psi(y,w)\geq z$ is equivalent to
\[
  y\geq
  \min\{z+r(w),\max\{\widetilde h^{-1}(z),z-r(w)\}\}.
\]
Indeed, it holds if $y-r(w)\geq z$, or if both $h(y)\geq z$ and $y+r(w)\geq z$.
The latter test uses the extended inverse also when $z=L$ or $z=U$.
The displayed threshold therefore gives the first coordinate of the inverse.
The formula is locally finite PL for $w>0$ near an interior $z\in(L,U)$.
Near $(L,w_0)$ with $w_0>0$, the radius is locally bounded, so $\widetilde h^{-1}(z)$ is below $z-r(w)$ near $L$ and the formula equals $z-r(w)$.
Near $(U,w_0)$ it equals $z+r(w)$ by the upper limit.
The formulas $z-r(w)$ for $z\leq L$ and $z+r(w)$ for $z\geq U$ hold on the exterior regions, and both are affine on every strip $2^{-m-1}\leq w\leq2^{-m}$.
Both the map and its inverse are consequently locally finite PL for $w>0$.

At $w=0$, the map is $h$ on the spatial coordinate.
On $I_M\times[0,2^{-M}]$ the map is $(y,w)\mapsto(h(y),w)$ by the agreement already proved, so its inverse on $J_M\times[0,2^{-M}]$ is $(z,w)\mapsto(h^{-1}(z),w)$.
The interiors of $I_M$ and $J_M$ exhaust $\R$ and $(L,U)$ respectively.
This supplies PL neighbourhoods of every domain and image point over $w=0$ (locality on compact subpolyhedral neighbourhoods, \lk{proposition.A.11.2}{Proposition\nobreakspace A.11.2\null }).
The identity at $w=1$ follows from $r(1)=0$, and on the core the median equals $y$ because $h(y)=y$.

Every increasing map that fixes $J$ pointwise maps each exterior ray into itself, proving the clamp identity.
If $\delta_-,\delta_+\leq1$, the slopes of $h$ are at most $1$.
The minimum and maximum preserve the $1$-Lipschitz bound in $y$, so it also holds for every $\psi(-,w)$.
Since the core endpoints are fixed, the two ray inequalities follow.
The inverse slopes of $h$ are at least $1$ and $h^{-1}$ tends to $\pm\infty$ at the corresponding endpoints.
Subtracting $z$ gives the claimed extended displacement.
\end{proof}

\begin{construction}[Median dyadic zoom]
\label{con:emod-dyadic-zoom}
Let $0<a<b$ and put $\delta=b-a$.
Use \lk{construction.19.1.2}{Construction\nobreakspace 19.1.2\null } with $(L,p,q,U)=(-b,-a,a,b)$ and $\kappa=1+\delta$.
Write
\[
  \operatorname{dy}_{a,b}=h,\qquad
  R_a=a+D,\qquad r_{a,b}=r,\qquad \psi_{a,b}=\psi .
\]
For each integer $j\geq0$, put $b_j=b-\delta\,2^{-j}$.
The target of the one-dimensional parameterized chart is
\[
  \mathcal U_{1\mathrm D}(b)=(\R\times(0,1])\cup((-b,b)\times\{0\}).
\]
For every $n\geq1$, define the coordinatewise map
\[
  \psi_{a,b}^n(x,w)=(\psi_{a,b}(x_1,w),\ldots,\psi_{a,b}(x_n,w))
  \qquad(x\in\R^n,\ 0\leq w\leq1).
\]
\end{construction}

\begin{lemma}[The median dyadic zoom is eventually constant and nonexpanding]
\label{lem:emod-dyadic-zoom-fixed}
Let $0<a<b$ and use \lk{construction.19.1.4}{Construction\nobreakspace 19.1.4\null }.
\begin{enumerate}[label=\textup{(\roman*)}]
  \item\ilb{item:emod-dyadic-zoom-fixed-regions-eventual-constancy-zooms}
    For every $(y,w)\in\R\times[0,1]$, we have $\psi_{a,b}(y,1)=y$, and if $\abs{y}\leq a$, then $\psi_{a,b}(y,w)=y$.
    For every integer $M\geq0$ and every $(y,w)\in[-a-M,a+M]\times[0,2^{-M}]$, we have $\psi_{a,b}(y,w)=\operatorname{dy}_{a,b}(y)$.
    For every $w\in(0,1]$, we have $\psi_{a,b}(R_a(w),w)\in[a,b)$.
  \item\ilb{item:emod-dyadic-zoom-nonexpanding-positive-ray}
    If $b-a\leq1$, then for every $y\geq0$ and every $w\in[0,1]$,
    \[
      \psi_{a,b}(y,w)\leq y.
    \]
\end{enumerate}
\end{lemma}
\begin{proof}[prf:emod-dyadic-zoom-fixed]
For the symmetric specialization of \lk{construction.19.1.4}{Construction\nobreakspace 19.1.4\null }, the estimate of \lk{section*.2290}{Lemma\nobreakspace 19.1.3\null \nobreakspace\textup{{\textup  {(ii)}}\null }} reads
\begin{equation}\label{eq:emod-median-dyadic-displacement}
  \abs{\operatorname{dy}_{a,b}(y)-y}\leq(1+\delta)(\abs{y}-a)
  \qquad (\abs{y}\geq a).
\end{equation}
The identity and fixed-core properties are those of \lk{section*.2289}{Lemma\nobreakspace 19.1.3\null \nobreakspace\textup{{\textup  {(i)}}\null }}.
The agreement interval is $[-a-M,a+M]$ and the moving right endpoint is $a+D(w)=R_a(w)$ by \lk{section*.2290}{Lemma\nobreakspace 19.1.3\null \nobreakspace\textup{{\textup  {(ii)}}\null }}.
For $\delta\leq1$, the nonexpansion in \lk{section*.2291}{Lemma\nobreakspace 19.1.3\null \nobreakspace\textup{{\textup  {(iii)}}\null }} gives $\psi_{a,b}(y,w)\leq y$ for $y\geq a$.
On $[0,a]$ the map is the identity.
\end{proof}

\begin{lemma}[The median dyadic zoom is a PL homeomorphism onto $\mathcal U_{1\mathrm D}(b)$]
\label{lem:emod-dyadic-zoom}
Let $0<a<b$ and use \lk{construction.19.1.4}{Construction\nobreakspace 19.1.4\null }.
\begin{enumerate}[label=\textup{(\roman*)}]
  \item\ilb{item:emod-dyadic-zoom-locally-finite-pl-homeomorphism}
    The map
    \begin{equations*}[rL]
      \R\times[0,1]&\longrightarrow\mathcal U_{1\mathrm D}(b),\\
      (y,w)&\longmapsto\bigl(\psi_{a,b}(y,w),w\bigr),
    \end{equations*}
    is a locally finite PL homeomorphism with locally finite PL inverse.
    It is strictly increasing in $y$ with positive $y$-slope on every affine piece, and for every integer $M\geq0$, the first coordinate of the inverse equals $\operatorname{dy}_{a,b}^{-1}(z)$ on $[-b_M,b_M]\times[0,2^{-M}]$.
  \item\ilb{item:emod-dyadic-zoom-odd-displacement}
    For every $(y,w)\in\R\times[0,1]$, we have $\psi_{a,b}(-y,w)=-\psi_{a,b}(y,w)$, and for every $y\in\R$ and every $w\in(0,1]$, we have $\abs{\psi_{a,b}(y,w)-y}\leq r_{a,b}(w)$.
\end{enumerate}
\end{lemma}
\begin{proof}[prf:emod-dyadic-zoom]
The PL isomorphism and positive slopes follow from \lk{section*.2289}{Lemma\nobreakspace 19.1.3\null \nobreakspace\textup{{\textup  {(i)}}\null }}.
In the symmetric specialization, $J_M=[-b_M,b_M]$, so \lk{section*.2290}{Lemma\nobreakspace 19.1.3\null \nobreakspace\textup{{\textup  {(ii)}}\null }} gives the asserted formula for the inverse on $[-b_M,b_M]\times[0,2^{-M}]$ and the displacement bound for $w>0$.
The profile $\operatorname{dy}_{a,b}$ is odd because the two face widths are equal and the core is centered at zero.
Negating the median formula exchanges the lower and upper displacement bounds, so $\psi_{a,b}$ is odd at every $w$.
\end{proof}

\begin{lemma}[Coordinatewise dyadic zooms commute with clamping and the sup norm]
\label{lem:emod-dyadic-zoom-clamping}
Let $0<a<b$, $n\geq1$, $x\in\R^n$, $w\in[0,1]$, and $0<r\leq a$, and use \lk{construction.19.1.4}{Construction\nobreakspace 19.1.4\null } and \lk{notation.17.1.2}{Notation\nobreakspace 17.1.2\null }.
Then
\begin{equations*}[rL]
  \norm{\psi_{a,b}^n(x,w)}_\infty&=\psi_{a,b}(\norm{x}_\infty,w),\\
  \clamp_{D_r}\circ\psi_{a,b}^n(-,w)&=\clamp_{D_r},
\end{equations*}
and for every closed interval $[\alpha,\beta]\subseteq[-a,a]$ with $\alpha<\beta$, we have $\clamp_{[\alpha,\beta]}\circ\psi_{a,b}(-,w)=\clamp_{[\alpha,\beta]}$.
\end{lemma}
\begin{proof}[prf:emod-dyadic-zoom-clamping]
By \lk{lemma.19.1.6}{Lemma\nobreakspace 19.1.6\null }, $\psi_{a,b}(-,w)$ is strictly increasing and odd, so $\abs{\psi_{a,b}(x_i,w)}=\psi_{a,b}(\abs{x_i},w)$ for every $1\leq i\leq n$.
Taking the maximum over $1\leq i\leq n$ gives $\norm{\psi_{a,b}^n(x,w)}_\infty=\psi_{a,b}(\norm{x}_\infty,w)$.
Let $[\alpha,\beta]\subseteq[-a,a]$ with $\alpha<\beta$.
Since $\psi_{a,b}(-,w)$ is strictly increasing and fixes $[\alpha,\beta]$ pointwise (\lk{section*.2293}{Lemma\nobreakspace 19.1.5\null \nobreakspace\textup{{\textup  {(i)}}\null }}), it maps $[\beta,\infty)$ into $[\beta,\infty)$ and $(-\infty,\alpha]$ into $(-\infty,\alpha]$, so $\clamp_{[\alpha,\beta]}\circ\psi_{a,b}(-,w)=\clamp_{[\alpha,\beta]}$.
Applying this coordinatewise to $[-r,r]$ gives $\clamp_{D_r}\circ\psi_{a,b}^n(-,w)=\clamp_{D_r}$.
\end{proof}

\begin{construction}[Dyadic exhaustion onto a box over a row]
\label{con:emod-row-box-zoom}
Let $n\geq1$, $k\geq0$, and $0\leq m\leq k$, let $P$ be a parameter polytope (\lk{definition.11.2.39}{Definition\nobreakspace 11.2.39\null }), and let $E\in\Past^+(\FlagR{n}\times\DSt{k}\times P)$.
Fix $\delta_m\in(0,1/4)$ and radii $0<a_i<b_i$ for $1\leq i\leq n$, and put $B'=\prod_{i=1}^n[-b_i,b_i]$.
Using the cumulative heights $T_j$ of \lk{notation.19.1.1}{Notation\nobreakspace 19.1.1\null }:
\begin{enumerate}[label=\textup{(\arabic*)}]
  \item\ilb{item:emod-row-box-zoom-locus-collar-neighbourhoods}
    When $m=0$, put $\BZoom^{\mathrm{row}}_0=\{e_0\}\times P$ and, for $\varepsilon\in(0,1/2]$, put $N_0(\varepsilon)=\{T_1\leq\varepsilon\}\times P$.
    When $m\geq1$, put $\BZoom^{\mathrm{row}}_m=\{T_m\geq1-\delta_m,\ T_{m+1}=0\}\times P\subseteq\Row_m^k\times P$ and, for $\varepsilon\in(0,1/2]$, put
    \[
      N_m(\varepsilon)=\bigl\{T_m\geq1-\delta_m-\varepsilon\delta_m,\ T_{m+1}\leq\varepsilon\bigr\}\times P.
    \]
  \item\ilb{item:emod-row-box-zoom-rowwise-parameter}
    Define the PL map $w_m\colon\DSt{k}\times[0,1]_s\to[0,1]$ by
    \[
      w_m(t,s)=
      \left\{\begin{equations*}[l'l][t]
        \min\{1,\,T_1(t)+(1-s)\}, & m=0,\\
        \min\bigl\{1,\,T_{m+1}(t)+\tfrac{1}{\delta_m}\max\{0,\,1-\delta_m-T_m(t)\}+(1-s)\bigr\}, & m\geq1.
      \end{equations*}\right.
    \]
  \item\ilb{item:emod-row-box-zoom-coordinatewise-map}
    Define $\Phi\colon\R^n\times\DSt{k}\times P\times[0,1]_s\to\R^n\times\DSt{k}\times P\times[0,1]_s$ by
    \[
      \Phi(x,t,q,s)=\Bigl(\bigl(\psi_{a_1,b_1}(x_1,w_m(t,s)),\ldots,\psi_{a_n,b_n}(x_n,w_m(t,s))\bigr),\,t,\,q,\,s\Bigr)
    \]
    (\lk{construction.19.1.4}{Construction\nobreakspace 19.1.4\null }), set
    \[
      \mathcal U=\bigl(\R^n\times\DSt{k}\times P\times[0,1)\bigr)\cup\Bigl(\bigl(\operatorname{int}(B')\times\BZoom^{\mathrm{row}}_m\cup\R^n\times((\DSt{k}\times P)\setminus\BZoom^{\mathrm{row}}_m)\bigr)\times\{1\}\Bigr),
    \]
    and put $\mathcal E=\Phi^*((E\times[0,1]_s)|_{\mathcal U})$.
\end{enumerate}
\end{construction}

\begin{definition}[Box avoidance]
\label{def:emod-box-avoidance}
Let $n\geq1$ and $k\geq0$, let $P$ be a parameter polytope, let $E$ be a flagged-stratified family over $\DSt{k}\times P$, let $Q\subseteq\Row_j^k\times P$ for some $0\leq j\leq k$, and write $E_Q^{\leq d}=E_{\Row_j^k\times P}^{\leq d}\cap(\R^n\times Q)$ (\lk{notation.13.2.14}{Notation\nobreakspace 13.2.14\null }).
A box $B=\prod_{i=1}^n[-M_i,M_i]$ with all $M_i>0$ \emph{avoids $E$ with margin $\varepsilon>0$ over $Q$} if for every $1\leq i\leq n$,
\[
  E_Q^{\leq n-i}\cap\Bigl(\R^{i-1}\times\bigl\{\abs{x_i}\geq M_i-\varepsilon\bigr\}\times\prod_{j>i}\bigl[-M_j-\varepsilon,M_j+\varepsilon\bigr]\times Q\Bigr)=\varnothing.
\]
\end{definition}

\begin{lemma}[Dyadic exhaustion onto a box preserves escape families and collars]
\label{lem:emod-collar-exhaustion}
Let $n$, $k$, $m$, $P$, $E$, and $\delta_m$ be as in \lk{construction.19.1.8}{Construction\nobreakspace 19.1.8\null }.
Let $\varepsilon_*\in(0,1/2]$ and $\eta_0\in(0,1/4)$, and suppose that $B=\prod_{i=1}^n[-M_i,M_i]$ is collared in $E$ over $N_m(\varepsilon_*)$ with two-sided normal collar width $\eta_0$ (\lk{definition.17.1.6}{Definition\nobreakspace 17.1.6\null }) and avoids $E$ with margin $\tfrac12\eta_0$ over $\BZoom^{\mathrm{row}}_m$ (\lk{definition.19.1.9}{Definition\nobreakspace 19.1.9\null }).
For every $1\leq i\leq n$, let $M_i<a_i<b_i\leq M_i+\tfrac12\eta_0$, and let $\Phi$, $\mathcal U$, and $\mathcal E$ be as in \lk{section*.2302}{Construction\nobreakspace 19.1.8\null \nobreakspace\textup{{\textup  {(3)}}\null }}.
Then:
\begin{enumerate}[label=\textup{(\roman*)}]
  \item\ilb{item:emod-collar-exhaustion-zoom-isomorphism-deformed-escape-family}
    $\Phi$ is a coordinatewise locally finite PL flag isomorphism onto the open subset $\mathcal U$, and $\mathcal E\in\Past^+(\FlagR{n}\times\DSt{k}\times(P\times[0,1]_s))$ with $\mathcal E|_{s=0}=E$;
  \item\ilb{item:emod-collar-exhaustion-fixed-regions-deformation}
    $\mathcal E$ is constant in $s$ on the following regions:
    \begin{enumerate}[label=\textup{(\alph*)}]
      \item $\mathcal E|_{\prod_{i=1}^n[-a_i,a_i]}=(E|_{\prod_{i=1}^n[-a_i,a_i]})\times[0,1]_s$;
      \item if $m\geq1$, then $\mathcal E|_{\{T_m\leq1-2\delta_m\}}=(E|_{\{T_m\leq1-2\delta_m\}})\times[0,1]_s$;
      \item if $m<k$, then $\mathcal E|_{\Delta^{[m+1,k]}}=(E|_{\Delta^{[m+1,k]}})\times[0,1]_s$;
    \end{enumerate}
  \item\ilb{item:emod-collar-exhaustion-uniform-collars-during}
    $B$ is collared in $\mathcal E$ over $N_m(\varepsilon_*)\times[0,1]_s$ with two-sided normal collar width $\eta_0'=\min_i(a_i-M_i)\in(0,\tfrac12\eta_0)$ (\lk{definition.17.1.6}{Definition\nobreakspace 17.1.6\null });
  \item\ilb{item:emod-collar-exhaustion-endpoint-continuation}
    $\mathcal E|_{\R^n\times\BZoom^{\mathrm{row}}_m\times\{1\}}=\operatorname{ext}(E\|_{B\times\BZoom^{\mathrm{row}}_m})$ (\lk{construction.17.1.12}{Construction\nobreakspace 17.1.12\null }).
\end{enumerate}
\end{lemma}
\begin{proof}[prf:emod-collar-exhaustion]
\emph{Step~1: $\mathcal E$ is flagged-stratified with flag-compact fibres.}
By \lk{lemma.19.1.6}{Lemma\nobreakspace 19.1.6\null }, $\mathcal U$ is open and $\Phi\colon\R^n\times\DSt{k}\times(P\times[0,1]_s)\xrightarrow{\cong}\mathcal U$ is a coordinatewise strictly increasing locally finite PL flag isomorphism over $\DSt{k}\times(P\times[0,1]_s)$.
Let $(t,q,s)\in\DSt{k}\times P\times[0,1]_s$.
By \lk{construction.19.1.8}{Construction\nobreakspace 19.1.8\null }, $w_m(t,s)=0$ if and only if $(t,q)\in\BZoom^{\mathrm{row}}_m$ and $s=1$.
By \lk{section*.2280}{Theorem\nobreakspace 18.4.2\null \nobreakspace\textup{{\textup  {(ii)}}\null }}, $E\times[0,1]_s\in\Past^+(\FlagR{n}\times\DSt{k}\times(P\times[0,1]_s))$.
The open pullback $\mathcal E=\Phi^*((E\times[0,1]_s)|_{\mathcal U})$ is flagged over $\DSt{k}\times(P\times[0,1]_s)$ by \lk{lemma.18.1.13}{Lemma\nobreakspace 18.1.13\null }.
When $w_m(t,s)>0$, $\Phi(-,t,q,s)$ is a PL flag homeomorphism of $\R^n$, so the fibre $\mathcal E_{(t,q,s)}$ is flag-compact.
When $w_m(t,s)=0$, put $\phi_0=\pr_{\R^n}\Phi(-,t,q,1)\colon\R^n\xrightarrow{\cong}\operatorname{int}(B')$.
By \lk{section*.2293}{Lemma\nobreakspace 19.1.5\null \nobreakspace\textup{{\textup  {(i)}}\null }}, $\phi_0$ equals the identity on $\prod_{i=1}^n[-a_i,a_i]$, and by \lk{lemma.19.1.7}{Lemma\nobreakspace 19.1.7\null }, $\clamp_B\circ\phi_0=\clamp_B$.
Fix $x\in\R^n$ and take $J=\{i:\abs{x_i}\geq M_i\}$ with the signs of the corresponding $x_i$. If $J$ is empty, both maps fix $x$. Otherwise use the collar of the face with these signed coordinates.
For $i\notin J$, both maps fix $x_i$. For $i\in J$, monotonicity and fixation of $\pm M_i$ put both output coordinates in the same signed interval $[M_i,b_i]$ or $[-b_i,-M_i]$.
Since $b_i\leq M_i+\tfrac12\eta_0$, these intervals lie in the corresponding face collars of width $\eta_0$.
Moving one coordinate at a time within this same corner collar keeps the point in one stratum of $E_{(t,q)}$ (\lk{section*.2057}{Lemma\nobreakspace 17.1.7\null \nobreakspace\textup{{\textup  {(i)}}\null }}). Thus $\phi_0(x)$ and $\clamp_B(x)$ lie in the same stratum.
Thus $\mathcal E_{(t,q,1)}=\phi_0^*(E_{(t,q)}|_{\operatorname{int}(B')})$ is clamp-invariant beyond $B$, has $B$ collared with width $\eta_0'$, and agrees with $E_{(t,q)}$ on $\operatorname{int}(B)$.

Put $F=E\|_{B\times\BZoom^{\mathrm{row}}_m}$.
The locus $\BZoom^{\mathrm{row}}_m$ is a parameter polytope inside a single row (\lk{construction.19.1.8}{Construction\nobreakspace 19.1.8\null }, \lk{definition.11.2.39}{Definition\nobreakspace 11.2.39\null }), so $F$ is a normal family on $B$ over it (\lk{lemma.18.1.20}{Lemma\nobreakspace 18.1.20\null }, \lk{lemma.17.1.11}{Lemma\nobreakspace 17.1.11\null }, \lk{section*.2064}{Lemma\nobreakspace 17.1.10\null \nobreakspace\textup{{\textup  {(i)}}\null }}).
Let $\rho>0$ be a collar width of $F$.
Then $\operatorname{ext}(F)\in\Past(\FlagR{n}\times\BZoom^{\mathrm{row}}_m)$, and for every $1\leq i\leq n$, $\operatorname{ext}(F)$ is invariant under translation in $x_i$ on $\{x_i>M_i-\rho\}$ and on $\{x_i<-M_i+\rho\}$ (\lk{section*.2072}{Lemma\nobreakspace 17.1.14\null \nobreakspace\textup{{\textup  {(ii)}}\null }}).
Hence the fibre $\operatorname{ext}(F)_{(t,q)}\in\Past(\FlagR{n})$ has $B$ collared with width $\rho$, is clamp-invariant beyond $B$ (\lk{section*.2099}{Lemma\nobreakspace 17.1.37\null \nobreakspace\textup{{\textup  {(i)}}\null }}), and agrees with $E_{(t,q)}$ on $\operatorname{int}(B)$ (\lk{section*.2068}{Lemma\nobreakspace 17.1.13\null \nobreakspace\textup{{\textup  {(i)}}\null }}).
By \lk{lemma.17.1.38}{Lemma\nobreakspace 17.1.38\null } with the common collar width $\min\{\rho,\eta_0'\}$, $\mathcal E_{(t,q,1)}=\operatorname{ext}(F)_{(t,q)}\in\Past(\FlagR{n})$.

\emph{Step~2: stratumwise skeleton properness.}
Fix $0\leq j\leq k$, put $S=\Row_j^k\times P\times[0,1]_s$, and fix $0\leq d\leq n-1$.
Set $\Sigma=(E\times[0,1]_s)_S^{\leq d}=E_{\Row_j^k\times P}^{\leq d}\times[0,1]_s$, $p_d=(\last_d,\pr_S)\colon\R^n\times S\to\R^d\times S$, and $V=p_d(\mathcal U\cap(\R^n\times S))$.
By \lk{proposition.18.1.18}{Proposition\nobreakspace 18.1.18\null }, it suffices to show that $\Sigma\cap p_d^{-1}(V)\subseteq\mathcal U$.
Let $(y,t,q,s)\in\Sigma\cap p_d^{-1}(V)$.
If $w_m(t,s)>0$, then $\mathcal U$ contains $\R^n\times\{(t,q,s)\}$, so $(y,t,q,s)\in\mathcal U$.
Otherwise $w_m(t,s)=0$, so $s=1$, $(t,q)\in\BZoom^{\mathrm{row}}_m$, and $j=m$, and membership in $p_d^{-1}(V)$ implies that for every $\ell>n-d$, $\abs{y_\ell}<b_\ell$.
For $i=n-d,\ldots,1$ in descending order, assume that for every $\ell>i$, $\abs{y_\ell}<b_\ell$.
Since for every $\ell>i$ we have $b_\ell\leq M_\ell+\tfrac12\eta_0$, and $(y,t,q)\in E_{\BZoom^{\mathrm{row}}_m}^{\leq d}\subseteq E_{\BZoom^{\mathrm{row}}_m}^{\leq n-i}$ (\lk{definition.19.1.9}{Definition\nobreakspace 19.1.9\null }), box avoidance with margin $\tfrac12\eta_0$ over $\BZoom^{\mathrm{row}}_m$ gives $\abs{y_i}<M_i-\tfrac12\eta_0<b_i$.
Hence $y\in\operatorname{int}(B')$, so $(y,t,q,1)\in\mathcal U$.
This proves that $(\last_d,\pr_S)$ is proper on $\mathcal E_S^{\leq d}$.

\emph{Step~3: clauses~\lk{section*.2303}{\textup{{\textup  {(i)}}\null }}--\lk{section*.2306}{\textup{{\textup  {(iv)}}\null }}.}
By Steps~1--2 and \lk{theorem.18.2.5}{Theorem\nobreakspace 18.2.5\null }, $\mathcal E\in\Past^+(\FlagR{n}\times\DSt{k}\times(P\times[0,1]_s))$, proving~\lk{section*.2303}{\textup{{\textup  {(i)}}\null }}.
By \lk{construction.19.1.8}{Construction\nobreakspace 19.1.8\null } and \lk{section*.2293}{Lemma\nobreakspace 19.1.5\null \nobreakspace\textup{{\textup  {(i)}}\null }}, $\Phi$ is the identity on $\prod_{i=1}^n[-a_i,a_i]\supseteq B^{+\eta_0'}$, at $s=0$, on $\{T_m\leq1-2\delta_m\}$ when $m\geq1$, and on $\Delta^{[m+1,k]}$ when $m<k$, giving~\lk{section*.2304}{\textup{{\textup  {(ii)}}\null }} and~\lk{section*.2305}{\textup{{\textup  {(iii)}}\null }}.
For~\lk{section*.2306}{\textup{{\textup  {(iv)}}\null }}, put $W=\mathcal E|_{\R^n\times\BZoom^{\mathrm{row}}_m\times\{1\}}$ and let $F$ and $\rho$ be as in Step~1.
Both $W$ and $\operatorname{ext}(F)$ are flagged-stratified families over $\DSt{0}\times\BZoom^{\mathrm{row}}_m$ (\lk{lemma.18.1.20}{Lemma\nobreakspace 18.1.20\null }, \lk{section*.2072}{Lemma\nobreakspace 17.1.14\null \nobreakspace\textup{{\textup  {(ii)}}\null }}), in which $B$ is collared with width $\min\{\rho,\eta_0'\}$, and they agree on $\operatorname{int}(B)\times\BZoom^{\mathrm{row}}_m$.
Choose a finite triangulation of $\BZoom^{\mathrm{row}}_m$ (\lk{proposition.A.11.13}{Proposition\nobreakspace A.11.13\null }).
On every closed simplex $\sigma\cong\Delta^q$ of this triangulation, $W|_{\R^n\times\sigma}$ and $\operatorname{ext}(F)|_{\R^n\times\sigma}$ are partitions into connected subsets that are clamp-invariant beyond $B$ (by Step~1 fibrewise), have $B$ collared with width $\min\{\rho,\eta_0'\}$, and agree on $\operatorname{int}(B)\times\sigma$, so \lk{lemma.17.1.38}{Lemma\nobreakspace 17.1.38\null } yields $W|_{\R^n\times\sigma}=\operatorname{ext}(F)|_{\R^n\times\sigma}$.
Since every stratum of a triangulated partition is path-connected by a PL path decomposing into finitely many subsegments each contained in $\R^n\times\sigma$ for a single closed simplex $\sigma$ (\lk{definition.11.2.5}{Definition\nobreakspace 11.2.5\null }), it follows that $W=\operatorname{ext}(F)$ on $\R^n\times\BZoom^{\mathrm{row}}_m$.
\end{proof}

\begin{lemma}[Flag-compactness depends only on the complement of a compact set]
\label{lem:emod-flag-compact-local-change}
Let $n\geq1$, let $E$ and $E'$ be flagged-stratified partitions of $\FlagR{n}$ (\lk{definition.13.2.25}{Definition\nobreakspace 13.2.25\null }), and let $K\subseteq\R^n$ be a compact subset such that $E|_{\R^n\setminus K}=E'|_{\R^n\setminus K}$ (\lk{definition.13.2.9}{Definition\nobreakspace 13.2.9\null }).
If $E'$ is flag-compact (\lk{definition.13.6.3}{Definition\nobreakspace 13.6.3\null }), then $E$ is flag-compact.
\end{lemma}
\begin{proof}[prf:emod-flag-compact-local-change]
Choose a PL flag homeomorphism $h\colon\R^n\xrightarrow{\cong}\R^n$ such that $Y'=(h^{-1})^*E'\in\Past(\FlagR{n})$ with end radius $R'>0$ (\lk{definition.13.6.3}{Definition\nobreakspace 13.6.3\null }, \lk{definition.13.6.2}{Definition\nobreakspace 13.6.2\null }).
Put $Y=(h^{-1})^*E$.
By \lk{lemma.18.1.13}{Lemma\nobreakspace 18.1.13\null }, $Y$ is a flagged-stratified partition of $\FlagR{n}$, and by \lk{section*.1381}{Lemma\nobreakspace 13.3.3\null \nobreakspace\textup{{\textup  {(i)}}\null }}, $Y|_{\R^n\setminus h(K)}=Y'|_{\R^n\setminus h(K)}$.
Since $h(K)$ is compact, choose $R>R'$ such that $h(K)\subseteq(-R,R)^n$.
For every $1\leq i\leq n$ and $\epsilon\in\{-,+\}$, let $x$ and $x+te_i$ lie in $\{\epsilon x_i>R\}$.
The segment joining them lies in $\{\epsilon x_i>R\}\subseteq\R^n\setminus h(K)$ and lies in one stratum of $Y'$ because $R'$ is an end radius of $Y'$; being connected, it lies in one piece of $Y'|_{\R^n\setminus h(K)}=Y|_{\R^n\setminus h(K)}$ and hence in one stratum of $Y$.
Therefore $Y\in\Past(\FlagR{n})$ with end radius $R$ (\lk{definition.13.6.2}{Definition\nobreakspace 13.6.2\null }, \lk{corollary.13.4.44}{Corollary\nobreakspace 13.4.44\null }), so $E$ is flag-compact.
\end{proof}

\begin{construction}[The cutoff-collar map]
\label{con:emod-cutoff-map}
Let $n\geq1$, $k\geq0$, and $0\leq m\leq k$, let $P$ be a parameter polytope (\lk{definition.11.2.39}{Definition\nobreakspace 11.2.39\null }), and fix a closed box $B=\prod_{i=1}^n[-M_i,M_i]$ with $M_i\geq1$ for every $1\leq i\leq n$ (\lk{notation.17.1.2}{Notation\nobreakspace 17.1.2\null }).
Fix $\delta_m\in(0,1/8)$, $\delta\in(0,1/4)$, and $\varepsilon\in(0,\delta/16)$.
\begin{enumerate}[label=\textup{(\arabic*)}]
  \item\ilb{item:emod-cutoff-map-avoidance-regions}
    For every $1\leq i\leq n$, define the compact avoidance region
    \[
      A_i=\Bigl(\prod_{r<i}[-M_r-2,M_r+2]\Bigr)\times\bigl\{x_i\in\R:M_i-1\leq\abs{x_i}\leq M_i+2\bigr\}\times\Bigl(\prod_{j>i}[-M_j-2,M_j+2]\Bigr).
    \]
  \item\ilb{item:emod-cutoff-map-cutoff}
    Using \lk{notation.19.1.1}{Notation\nobreakspace 19.1.1\null } (with $T_0\equiv1$ when $m=0$), put $L=\{T_m\geq1-\delta_m\}\subseteq\Delta^k$ and $K=\{T_m\geq1-2\delta_m\}\subseteq\Delta^k$.
    Let $\theta_m\colon\Delta^k\to[0,1]$ be the PL function equal to $1$ on $L$, equal to $0$ on $\{T_m\leq1-\tfrac32\delta_m\}$, and affine in $T_m$ in between (taking $\theta_0\equiv1$ when $m=0$).
  \item\ilb{item:emod-cutoff-map-compression}
    Apply \lk{construction.14.8.26}{Construction\nobreakspace 14.8.26\null } on $D=B^{+2}$ over $\Delta^k$ to the endpoint-closed family of $2n$ faces $S_{i,\pm}=\{x_i=\pm M_i\}\cap B$ (\lk{section*.1849}{Lemma\nobreakspace 14.8.25\null \nobreakspace\textup{{\textup  {(ii)}}\null }}), in an order that depends only on $n$, with cutoff $(L,K,\theta_m)$ and parameters $(\delta,\varepsilon)$ (minimal gap $g\geq2>8\delta$).
    Extend the resulting PL map $G_s\colon B^{+2}\times\Delta^k\to B^{+2}$ ($s\in[0,1]$) by the identity outside $B^{+2}$ to a PL map $G_s\colon\R^n\times\Delta^k\to\R^n$ (\lk{proposition.A.11.13}{Proposition\nobreakspace A.11.13\null }), and define
    \[
      \Gamma_{\mathrm{cut}}\colon\R^n\times\DSt{k}\times(P\times[0,1]_s)\longrightarrow\R^n\times\DSt{k}\times P,
      \qquad
      \Gamma_{\mathrm{cut}}(x,t,p,s)=\bigl(G_s(x,t),\,t,\,p\bigr).
    \]
\end{enumerate}
\end{construction}

\begin{lemma}[Properties of the cutoff-collar map]
\label{lem:emod-cutoff-map}
Let $n\geq1$, $k\geq0$, $0\leq m\leq k$, $P$, $B$, $\delta_m$, $\delta$, $\varepsilon$, $A_i$, $K$, $\theta_m$, $G_s$, and $\Gamma_{\mathrm{cut}}$ be as in \lk{construction.19.1.12}{Construction\nobreakspace 19.1.12\null }.
There is a finitely piecewise affine map $H\colon\R^n\times[0,\varepsilon]\to\R^n$, depending only on $(B,\delta,\varepsilon)$, such that for every $(x,t,s)\in\R^n\times\Delta^k\times[0,1]$,
\[
  H(x,0)=x
  \qquad\text{and}\qquad
  G_s(x,t)=H\bigl(x,\,\varepsilon\min\{s,\theta_m(t)\}\bigr).
\]
The map $G_s\colon\R^n\times\Delta^k\to\R^n$ has the following properties:
\begin{enumerate}[label=\textup{(\roman*)}]
  \item\ilb{item:emod-cutoff-map-compact-support}
    $G_s(x,t)=x$ outside $B^{+1}$, at $\ell^\infty$-distance greater than $\delta$ from $\partial B$, and, when $m\geq1$, on $\{T_m\leq1-\tfrac32\delta_m\}$, and $\norm{G_s(x,t)-x}_\infty<2\varepsilon<\delta/8$ everywhere;
  \item\ilb{item:emod-cutoff-map-local-dependence}
    for every $(x_0,t_0,s_0)\in\R^n\times\Delta^k\times[0,1]$, there exists a coordinate subset $I\subseteq\{1,\ldots,n\}$ such that on an open neighbourhood of $(x_0,t_0,s_0)$, $G_s(x,t)_r=x_r$ for every $r\notin I$ and $G_s(x,t)_r$ depends only on $(x_I,t,s)$ for every $r\in I$; whenever $I\neq\varnothing$ with $k_0=\min I$, we have $t_0\in K$ and $G_{s_0}(x_0,t_0)\in A_{k_0}$;
  \item\ilb{item:emod-cutoff-map-clamp}
    for every box $\widetilde D\boxin B$ at $\ell^\infty$-distance greater than $\delta$ from $\partial B$, we have $\clamp_{\widetilde D}\circ G_s(-,t)=\clamp_{\widetilde D}$.
\end{enumerate}
\end{lemma}
\begin{proof}[prf:emod-cutoff-map]
If $m\geq1$, then $\supp(\theta_m)\subseteq\{T_m\geq1-\tfrac32\delta_m\}\subseteq\operatorname{int}_{\Delta^k}(K)$, and if $m=0$, then $\theta_0=1$ and $L=K=\Delta^k$.
Hence \lk{construction.14.8.26}{Construction\nobreakspace 14.8.26\null } applies in \lk{section*.2311}{Construction\nobreakspace 19.1.12\null \nobreakspace\textup{{\textup  {(3)}}\null }}.

\emph{The map $H$.}
Carry out \lk{section*.2311}{Construction\nobreakspace 19.1.12\null \nobreakspace\textup{{\textup  {(3)}}\null }} over $\Delta^0$ with $L=K=\Delta^0$ and cutoff $1$, and write $H(x,s\varepsilon)$ for the resulting map at time $s$.
This defines a PL map $H\colon\R^n\times[0,\varepsilon]\to\R^n$ that depends only on $(B,\delta,\varepsilon)$, and $H$ is finitely piecewise affine because $H(x,u)=x$ for $x\notin B^{+2}$.
In the minimum defining $b_{v,s}(x,t)$ in \lk{construction.14.8.26}{Construction\nobreakspace 14.8.26\null }, the first two entries are $s\varepsilon$ and $\varepsilon\theta_m(t)$, and no other entry depends on $s$ or $t$.
Hence $G_s(x,t)=H(x,\varepsilon\min\{s,\theta_m(t)\})$.
For $s=0$ every $b_{v,s}$ vanishes, so $H(x,0)=x$.

\emph{Assertion~\lk{section*.2312}{\textup{{\textup  {(i)}}\null }}.}
On $B^{+2}\setminus B^{+1}$, every point lies at $\ell^\infty$-distance greater than $1>\delta$ from $\partial B=\bigcup_{i,\pm}S_{i,\pm}$, so \lk{section*.1854}{Lemma\nobreakspace 14.8.27\null \nobreakspace\textup{{\textup  {(iv)}}\null }} gives $G_s(x,t)=x$ outside $B^{+1}$ and at $\ell^\infty$-distance greater than $\delta$ from $\partial B$.
When $m\geq1$, $\theta_m=0$ on $\{T_m\leq1-\tfrac32\delta_m\}$, so $G_s(x,t)=H(x,0)=x$ there.
By \lk{section*.1851}{Lemma\nobreakspace 14.8.27\null \nobreakspace\textup{{\textup  {(i)}}\null }}, $\norm{G_s(x,t)-x}_\infty<2\varepsilon<\delta/8$ everywhere.

\emph{Assertion~\lk{section*.2313}{\textup{{\textup  {(ii)}}\null }}.}
On $\operatorname{int}(B^{+2})$, this is \lk{section*.1852}{Lemma\nobreakspace 14.8.27\null \nobreakspace\textup{{\textup  {(ii)}}\null }}, using $S_{i,\pm}^{[\delta]}\subseteq A_i$. Outside $\operatorname{int}(B^{+2})$, $G_s$ is locally the identity by~\lk{section*.2312}{\textup{{\textup  {(i)}}\null }}.

\emph{Assertion~\lk{section*.2314}{\textup{{\textup  {(iii)}}\null }}.}
Write $\widetilde D=\prod_{j=1}^n[\widetilde a_j,\widetilde b_j]$, so $-M_j+\delta<\widetilde a_j<\widetilde b_j<M_j-\delta$ for every $1\leq j\leq n$.
By \lk{construction.14.8.26}{Construction\nobreakspace 14.8.26\null } and \lk{section*.1851}{Lemma\nobreakspace 14.8.27\null \nobreakspace\textup{{\textup  {(i)}}\null }}, every coordinate $x_j$ moved by $G_s$ remains in $[M_j-2\varepsilon,M_j+2\varepsilon]\subseteq(\widetilde b_j,\infty)$ or $[-M_j-2\varepsilon,-M_j+2\varepsilon]\subseteq(-\infty,\widetilde a_j)$, whereas every coordinate in $[\widetilde a_j,\widetilde b_j]$ is fixed.
Hence $\clamp_{\widetilde D}\circ G_s(-,t)=\clamp_{\widetilde D}$.
\end{proof}

\begin{lemma}[Collaring a box by a cutoff pullback]
\label{lem:emod-cutoff-collar}
Let $n\geq1$, $k\geq0$, $0\leq m\leq k$, $P$, $B$, $\delta_m$, $\delta$, $\varepsilon$, $A_i$, and $\Gamma_{\mathrm{cut}}$ be as in \lk{construction.19.1.12}{Construction\nobreakspace 19.1.12\null }, let $E\in\Past^+(\FlagR{n}\times\DSt{k}\times P)$, and assume that
\[
  E^{\leq n-i}\cap\bigl(A_i\times\{T_m\geq1-2\delta_m\}\times P\bigr)=\varnothing
  \qquad(1\leq i\leq n)
\]
(\lk{notation.13.2.14}{Notation\nobreakspace 13.2.14\null }).
Then the pullback $\mathcal E=\Gamma_{\mathrm{cut}}^*E$ belongs to $\Past^+(\FlagR{n}\times\DSt{k}\times(P\times[0,1]_s))$ with $\mathcal E|_{s=0}=E$ and satisfies:
\begin{enumerate}[label=\textup{(\roman*)}]
  \item\ilb{item:emod-cutoff-collar-deformation-stationary-away-boundary}
    $\mathcal E=E\times[0,1]_s$ on $\{T_m\leq1-\tfrac32\delta_m\}$ (when $m\geq1$) and at $\ell^\infty$-distance greater than $\delta$ from $\partial B$;
  \item\ilb{item:emod-cutoff-collar-preservation-previously-continued-inner-boxes}
    for every box $\widetilde D\boxin B$ at $\ell^\infty$-distance greater than $\delta$ from $\partial B$ and every subset $Q\subseteq\DSt{k}\times P$ such that, for every $x\in B^{+2}\setminus\operatorname{int}(\widetilde D)$ and every $u\in Q$, the points $(x,u)$ and $(\clamp_{\widetilde D}(x),u)$ lie in one member of $E$ (\lk{notation.17.1.2}{Notation\nobreakspace 17.1.2\null }), we have $\mathcal E|_Q=(E|_Q)\times[0,1]_s$;
  \item\ilb{item:emod-cutoff-collar-endpoint-acquires-uniform}
    at $s=1$, $B$ is collared in $\mathcal E|_{s=1}$ over $\{T_m\geq1-\delta_m\}\times P$ with two-sided normal collar width $\varepsilon>0$ (\lk{definition.17.1.6}{Definition\nobreakspace 17.1.6\null });
  \item\ilb{item:emod-cutoff-collar-ambient-map-realizing-deformation}
    $\Gamma_{\mathrm{cut}}$ preserves relative spatial dimensions, and in particular:
    \begin{enumerate}[label=\textup{(\alph*)}]
      \item\ilb{item:emod-cutoff-collar-preservation-skeletal-filtration}
        for every $0\leq d\leq n$, if $(x,t,p,s)\in\mathcal E^{\leq d}$, then $(G_s(x,t),t,p)\in E^{\leq d}$;
      \item\ilb{item:emod-cutoff-collar-local-triangularity-near-stratum}
        for every $0\leq q\leq n$, near every point of a stratum of $\mathcal E$ of relative spatial dimension $n-q$, we have $G_s(x,t)_{\leq q}=x_{\leq q}$, and $G_s(x,t)_{>q}$ depends only on $(x_{>q},t,s)$.
    \end{enumerate}
\end{enumerate}
\end{lemma}
\begin{proof}[prf:emod-cutoff-collar]
\emph{Step~1: $\mathcal E=\Gamma_{\mathrm{cut}}^*E$ is a flagged-stratified family with preserved relative spatial dimensions.}
By \lk{section*.1466}{Lemma\nobreakspace 13.4.45\null \nobreakspace\textup{{\textup  {(i)}}\null }}, $E$ is a coordinate-flag row germ on $\R^n\times\DSt{k}\times P$ (\lk{definition.13.4.5}{Definition\nobreakspace 13.4.5\null }).
Fix $e'_0=(x_0,t_0,p_0,s_0)$ with $t_0\in\Row_j^k$, and let $a\in\{0,\ldots,n\}$ be the relative spatial dimension of the stratum of $E$ at $\Gamma_{\mathrm{cut}}(e'_0)=(G_{s_0}(x_0,t_0),t_0,p_0)$; put $c=n-a$.
Let $I\subseteq\{1,\ldots,n\}$ be the dependency subset near $(x_0,t_0,s_0)$ of \lk{section*.2313}{Lemma\nobreakspace 19.1.13\null \nobreakspace\textup{{\textup  {(ii)}}\null }}.
If $I\neq\varnothing$ with $k_0=\min I$, then $t_0\in K=\{T_m\geq1-2\delta_m\}$ and $G_{s_0}(x_0,t_0)\in A_{k_0}$, so the avoidance hypothesis $E^{\leq n-k_0}\cap(A_{k_0}\times K\times P)=\varnothing$ forces $a\geq n-k_0+1$.
Hence $I\subseteq\{c+1,\ldots,n\}$ in every case.
If $m\geq1$ and $j<m$, then $T_m(t_0)=0<1-\tfrac32\delta_m$, so $G_s=\id$ near $(x_0,t_0,s_0)$ (\lk{section*.2312}{Lemma\nobreakspace 19.1.13\null \nobreakspace\textup{{\textup  {(i)}}\null }}).
Otherwise $T_m$ belongs to the polytope factor $P_{\mathrm{row}}$ of \lk{construction.13.4.6}{Construction\nobreakspace 13.4.6\null } (or $\theta_0\equiv1$ when $m=0$), so $G_s$ is locally independent of $\nu=T_{>j}\in\DCone_{k-j}^{\mathrm{cum}}$.
Since $\Gamma_{\mathrm{cut}}$ fixes $t$ and $p$, \lk{section*.1480}{Lemma\nobreakspace 13.5.6\null \nobreakspace\textup{{\textup  {(ii)}}\null }} makes it trailing for $E$ at $e'_0$. By \lk{lemma.13.5.9}{Lemma\nobreakspace 13.5.9\null }, $\mathcal E=\Gamma_{\mathrm{cut}}^*E$ is a flagged-stratified family over $\DSt{k}\times(P\times[0,1]_s)$ whose stratum through $e'_0$ has relative spatial dimension~$a$.
In particular, this establishes~\lk{section*.2320}{\textup{{\textup  {(iv)}}\null }\nobreakspace \textup{{\textup  {(a)}}\null }}, and for a stratum of $\mathcal E$ of relative spatial dimension $a=n-q$ ($c=q$), the inclusion $I\subseteq\{q+1,\ldots,n\}$ gives~\lk{section*.2321}{\textup{{\textup  {(iv)}}\null }\nobreakspace \textup{{\textup  {(b)}}\null }}.

\emph{Step~2: $\mathcal E$ is an escape family.}
Since $G_s=\id$ outside the compact box $B^{+1}$ (\lk{section*.2312}{Lemma\nobreakspace 19.1.13\null \nobreakspace\textup{{\textup  {(i)}}\null }}), every fibre of $\mathcal E$ agrees outside $B^{+1}$ with the corresponding flag-compact fibre of $E$, hence is flag-compact by \lk{lemma.19.1.11}{Lemma\nobreakspace 19.1.11\null }.
Now fix $0\leq j\leq k$, put $S=\Row_j^k\times P\times[0,1]_s$ and $S'=\Row_j^k\times P$, fix $0\leq d\leq n-1$, and let $C\subseteq\R^d\times S$ be compact.
Let $K_d=\pr_{\R^d}(C)\subseteq\R^d$ and $K_{S'}=\pr_{S'}(C)\subseteq S'$, and put $K'_d=\{z\in\R^d:\operatorname{dist}_\infty(z,K_d)\leq2\varepsilon\}$; these sets are compact.
By~\lk{section*.2320}{\textup{{\textup  {(iv)}}\null }\nobreakspace \textup{{\textup  {(a)}}\null }} and the displacement bound $\norm{G_s(x,t)-x}_\infty<2\varepsilon$ (\lk{section*.2312}{Lemma\nobreakspace 19.1.13\null \nobreakspace\textup{{\textup  {(i)}}\null }}), every $(x,t,p,s)\in\mathcal E_S^{\leq d}\cap(\last_d,\pr_S)^{-1}(C)$ satisfies
\[
  \bigl(G_s(x,t),t,p\bigr)\in M:=E_{S'}^{\leq d}\cap(\last_d,\pr_{S'})^{-1}(K'_d\times K_{S'}).
\]
By \lk{section*.1507}{Definition\nobreakspace 13.6.4\null \nobreakspace\textup{{\textup  {(2)}}\null }}, $M$ is compact, so $\pr_{\R^n}(M)\subseteq[-R_M,R_M]^n$ for some $R_M>0$, and hence $\norm{x}_\infty\leq R_M+2\varepsilon$.
Thus $\mathcal E_S^{\leq d}\cap(\last_d,\pr_S)^{-1}(C)$ is a closed subset (\lk{lemma.13.4.46}{Lemma\nobreakspace 13.4.46\null }) of the compact set $[-(R_M+2\varepsilon),R_M+2\varepsilon]^n\times\pr_S(C)$, hence compact.
By \lk{theorem.18.2.5}{Theorem\nobreakspace 18.2.5\null }, $\mathcal E\in\Past^+(\FlagR{n}\times\DSt{k}\times(P\times[0,1]_s))$, and $\mathcal E|_{s=0}=E$ since $G_0=\id_{\R^n}$.

\emph{Step~3: clauses~\lk{section*.2316}{\textup{{\textup  {(i)}}\null }}--\lk{section*.2318}{\textup{{\textup  {(iii)}}\null }}.}
Clause~\lk{section*.2316}{\textup{{\textup  {(i)}}\null }} follows from \lk{section*.2312}{Lemma\nobreakspace 19.1.13\null \nobreakspace\textup{{\textup  {(i)}}\null }}.
For~\lk{section*.2317}{\textup{{\textup  {(ii)}}\null }}, put $\Omega=B^{+2}\setminus\operatorname{int}(\widetilde D)$ and $c=\clamp_{\widetilde D}$, and let $u=(t,p)\in Q$ and $s\in[0,1]$.
If $x\in\Omega$, then $y=G_s(x,t)\in B^{+2}$ and $c(y)=c(x)\in\partial\widetilde D$ (\lk{section*.2314}{Lemma\nobreakspace 19.1.13\null \nobreakspace\textup{{\textup  {(iii)}}\null }}), so $y\in\Omega$, and both $(x,u)$ and $(y,u)$ lie in the member of $E$ containing $(c(x),u)$.
If $x\notin\Omega$, then $G_s(x,t)=x$ (\lk{section*.2312}{Lemma\nobreakspace 19.1.13\null \nobreakspace\textup{{\textup  {(i)}}\null }}).
Hence, for every member $S$ of $E$,
\[
  \Gamma_{\mathrm{cut}}^{-1}(S)\cap(\R^n\times Q\times[0,1]_s)=\bigl(S\cap(\R^n\times Q)\bigr)\times[0,1]_s,
\]
and taking connected components gives $\mathcal E|_Q=(E|_Q)\times[0,1]_s$ (\lk{section*.1381}{Lemma\nobreakspace 13.3.3\null \nobreakspace\textup{{\textup  {(i)}}\null }}, \lk{section*.1382}{Lemma\nobreakspace 13.3.3\null \nobreakspace\textup{{\textup  {(ii)}}\null }}).
Clause~\lk{section*.2318}{\textup{{\textup  {(iii)}}\null }} follows from \lk{section*.1855}{Lemma\nobreakspace 14.8.27\null \nobreakspace\textup{{\textup  {(v)}}\null }} and \lk{section*.2057}{Lemma\nobreakspace 17.1.7\null \nobreakspace\textup{{\textup  {(i)}}\null }}.
\end{proof}

\begin{lemma}[Collaring and exhausting onto a terminal box]
\label{lem:emod-terminal-box-exhaustion}
Let $n\geq1$ and $k\geq0$, let $P$ be a parameter polytope (\lk{definition.11.2.39}{Definition\nobreakspace 11.2.39\null }), let $E\in\Past^+(\FlagR{n}\times\DSt{k}\times P)$, and let $B_{\mathrm{in}}\subseteq\R^n$ be a box (\lk{definition.17.1.1}{Definition\nobreakspace 17.1.1\null }).
Then there exist a box $B_k=\prod_{i=1}^n[-M_i,M_i]$ with $B_{\mathrm{in}}\boxin B_k$ and two homotopies $\mathcal E_1,\mathcal E_2\in\Past^+(\FlagR{n}\times\DSt{k}\times(P\times[0,1]_s))$ with $\mathcal E_1|_{s=0}=E$, $\mathcal E_1|_{s=1}=\mathcal E_2|_{s=0}$, and $E^{\mathrm{end}}=\mathcal E_2|_{s=1}$ such that:
\begin{enumerate}[label=\textup{(\roman*)}]
  \item\ilb{item:emod-terminal-box-exhaustion-fixed-loci}
    both homotopies are constant on $B_{\mathrm{in}}\times\DSt{k}\times P$, and when $k\geq1$ both are constant on $\R^n\times\Delta^{[0,k-1]}\times P$;
  \item\ilb{item:emod-terminal-box-exhaustion-continued-inner-boxes}
    for every box $\widetilde D\subseteq B_{\mathrm{in}}$ and every subset $Q\subseteq\DSt{k}\times P$ such that, for every $x\in\R^n$ and every $u\in Q$, the points $(x,u)$ and $(\clamp_{\widetilde D}(x),u)$ lie in one member of $E$ (\lk{notation.17.1.2}{Notation\nobreakspace 17.1.2\null }), both homotopies are constant on $\R^n\times Q$;
  \item\ilb{item:emod-terminal-box-exhaustion-collar-continuation}
    $B_k$ is collared in $E^{\mathrm{end}}$ over $\{e_k\}\times P$ (\lk{definition.17.1.6}{Definition\nobreakspace 17.1.6\null }), and
    \[
      E^{\mathrm{end}}|_{\R^n\times\{e_k\}\times P}
      =\operatorname{ext}\bigl(E^{\mathrm{end}}\|_{B_k\times\{e_k\}\times P}\bigr)
      \qquad\text{(\lk{construction.17.1.12}{Construction\nobreakspace 17.1.12\null }).}
    \]
\end{enumerate}
\end{lemma}
\begin{proof}[prf:emod-terminal-box-exhaustion]
Choose $\delta_k\in(0,1/8)$ and put $K_k=\{T_k\geq1-2\delta_k\}\times P\subseteq\Row_k^k\times P$ (with $T_0=1$, \lk{notation.19.1.1}{Notation\nobreakspace 19.1.1\null }).
By \lk{lemma.18.1.20}{Lemma\nobreakspace 18.1.20\null }, $E|_{K_k}$ is an escape family over $K_k$.
We choose $M_n,\ldots,M_1$ in this order.
Given $M_{i+1},\ldots,M_n$, the set
\[
  C_i=(E|_{K_k})^{\leq n-i}
  \cap\Bigl(\R^i\times\prod_{j>i}[-M_j-3,M_j+3]\times K_k\Bigr)
\]
is compact (\lk{section*.1507}{Definition\nobreakspace 13.6.4\null \nobreakspace\textup{{\textup  {(2)}}\null }}), so there is $M_i>3$ with $\abs{x_i}<M_i-3$ on $C_i$ and on $B_{\mathrm{in}}$.
Then $B_k=\prod_{i=1}^n[-M_i,M_i]$ satisfies $B_{\mathrm{in}}\boxin B_k$ and avoids $E$ with margin~$3$ over $K_k$ (\lk{definition.19.1.9}{Definition\nobreakspace 19.1.9\null }).
Choose $\delta\in(0,1/4)$ with $\delta<\operatorname{dist}_\infty(B_{\mathrm{in}},\partial B_k)$ and $\eta\in(0,\delta/16)$.
Applying \lk{lemma.19.1.14}{Lemma\nobreakspace 19.1.14\null } at $m=k$ to $E$ and $B_k$ with $(\delta_k,\delta,\eta)$ produces a homotopy $\mathcal E_1$ from $E$ to $E'$ that is constant on $B_{\mathrm{in}}\times\DSt{k}\times P$ and, when $k\geq1$, on $\{T_k\leq1-\tfrac32\delta_k\}\times P\supseteq\Delta^{[0,k-1]}\times P$ (\lk{section*.2316}{Lemma\nobreakspace 19.1.14\null \nobreakspace\textup{{\textup  {(i)}}\null }}).
In $E'$, the box $B_k$ is collared with two-sided normal collar width $\eta$ over $\{T_k\geq1-\delta_k\}\times P$ (\lk{section*.2318}{Lemma\nobreakspace 19.1.14\null \nobreakspace\textup{{\textup  {(iii)}}\null }}).
The skeleta of $E'$ are the slices at $s=1$ of the skeleta of $\mathcal E_1$ (\lk{lemma.18.1.19}{Lemma\nobreakspace 18.1.19\null }).
Since the cutoff map preserves the skeletal filtration (\lk{section*.2320}{Lemma\nobreakspace 19.1.14\null \nobreakspace\textup{{\textup  {(iv)}}\null }\nobreakspace\textup{{\textup  {(a)}}\null }}) and moves every coordinate by less than $\delta/8<1$ (\lk{section*.2312}{Lemma\nobreakspace 19.1.13\null \nobreakspace\textup{{\textup  {(i)}}\null }}), the box $B_k$ avoids $E'$ with margin~$2$ over $K_k$ (\lk{definition.19.1.9}{Definition\nobreakspace 19.1.9\null }).

For $1\leq i\leq n$, set $a_i=M_i+\tfrac14\eta$ and $b_i=M_i+\tfrac12\eta$.
Apply \lk{lemma.19.1.10}{Lemma\nobreakspace 19.1.10\null } at $m=k$ to $E'$ with box $B_k$, parameter $\delta_k/2$, collar width $\eta$, and radii $a_i,b_i$, and write $\Phi$ for the resulting dyadic exhaustion map (\lk{section*.2302}{Construction\nobreakspace 19.1.8\null \nobreakspace\textup{{\textup  {(3)}}\null }}).
The collar on $\{T_k\geq1-\delta_k\}\times P$ covers $N_k(1/2)$, and the margin-$2$ avoidance over $K_k\supseteq\BZoom^{\mathrm{row}}_k$ supplies box avoidance with margin $\tfrac12\eta$ over $\BZoom^{\mathrm{row}}_k$ (\lk{definition.19.1.9}{Definition\nobreakspace 19.1.9\null }).
The resulting homotopy $\mathcal E_2$ from $E'$ to $E^{\mathrm{end}}$ is constant on $B_k\supseteq B_{\mathrm{in}}$ and, when $k\geq1$, on $\{T_k\leq1-\delta_k\}\times P\supseteq\Delta^{[0,k-1]}\times P$ (\lk{section*.2304}{Lemma\nobreakspace 19.1.10\null \nobreakspace\textup{{\textup  {(ii)}}\null }}).
This proves~\lk{section*.2323}{\textup{{\textup  {(i)}}\null }}.

\emph{Assertion~\lk{section*.2325}{\textup{{\textup  {(iii)}}\null }}.}
The homotopy $\mathcal E_2$ keeps $B_k$ collared over $N_k(1/2)\supseteq\{e_k\}\times P$ (\lk{section*.2305}{Lemma\nobreakspace 19.1.10\null \nobreakspace\textup{{\textup  {(iii)}}\null }}).
Over $\{e_k\}\times P$, the zoom parameter is $w_k(e_k,s)=1-s$ (\lk{section*.2301}{Construction\nobreakspace 19.1.8\null \nobreakspace\textup{{\textup  {(2)}}\null }}), which is the zoom parameter $w_0$ over $\DSt{0}$.
Hence $\mathcal E_2|_{\R^n\times\{e_k\}\times P\times[0,1]_s}$ is the homotopy of \lk{lemma.19.1.10}{Lemma\nobreakspace 19.1.10\null } over $\DSt{0}\times P$ for the escape family $E'|_{\R^n\times\{e_k\}\times P}$ with the same box and radii (\lk{lemma.18.1.20}{Lemma\nobreakspace 18.1.20\null }, \lk{lemma.17.1.11}{Lemma\nobreakspace 17.1.11\null }, \lk{section*.1381}{Lemma\nobreakspace 13.3.3\null \nobreakspace\textup{{\textup  {(i)}}\null }}).
By \lk{section*.2306}{Lemma\nobreakspace 19.1.10\null \nobreakspace\textup{{\textup  {(iv)}}\null }}, $E^{\mathrm{end}}|_{\R^n\times\{e_k\}\times P}=\operatorname{ext}(E'\|_{B_k\times\{e_k\}\times P})$, and $E'\|_{B_k\times\{e_k\}\times P}=E^{\mathrm{end}}\|_{B_k\times\{e_k\}\times P}$ because $\mathcal E_2$ is constant on $B_k$.

\emph{Assertion~\lk{section*.2324}{\textup{{\textup  {(ii)}}\null }}.}
Let $\widetilde D$ and $Q$ be as in~\lk{section*.2324}{\textup{{\textup  {(ii)}}\null }}, and put $c=\clamp_{\widetilde D}$.
Since $\widetilde D$ lies at $\ell^\infty$-distance greater than $\delta$ from $\partial B_k$, $\mathcal E_1$ is constant on $\R^n\times Q$ (\lk{section*.2317}{Lemma\nobreakspace 19.1.14\null \nobreakspace\textup{{\textup  {(ii)}}\null }}), so $E'|_{\R^n\times Q}=E|_{\R^n\times Q}$.
For every $(x,u)\in\R^n\times Q$, all points of the segment from $(x,u)$ to $(c(x),u)$ have the same clamp, so the segment lies in one member of $E$ and hence in one member of $E'$.
Since $\widetilde D\subseteq\prod_{i=1}^n[-a_i,a_i]$, the spatial part $z=\pr_{\R^n}\Phi(x,u,s)$ satisfies $c(z)=c(x)$ for every $s\in[0,1]$ (\lk{lemma.19.1.7}{Lemma\nobreakspace 19.1.7\null }).
Thus $(z,u)$ and $(x,u)$ lie in the member of $E'$ containing $(c(x),u)$.
Over $Q\times[0,1]_s$, the preimage of every member $S$ of $E'$ under $(x,u,s)\mapsto(z,u)$ is therefore $(S\cap(\R^n\times Q))\times[0,1]_s$, and $\mathcal E_2$ is constant on $\R^n\times Q$ (\lk{section*.1381}{Lemma\nobreakspace 13.3.3\null \nobreakspace\textup{{\textup  {(i)}}\null }}, \lk{section*.1382}{Lemma\nobreakspace 13.3.3\null \nobreakspace\textup{{\textup  {(ii)}}\null }}).
\end{proof}

\section{Core chains}\label{sec:emod-core-chains}

A core chain is an escape family together with a moving chain of collared boxes adapted to its rows (\lk{definition.19.2.1}{Definition\nobreakspace 19.2.1\null }).
Restricting the family to the boxes and forgetting the boxes give the two maps of the zigzag of \lk{construction.19.2.5}{Construction\nobreakspace 19.2.5\null }.
In each degree, moving boxes reduce to fixed cubes (\lk{lemma.19.2.10}{Lemma\nobreakspace 19.2.10\null }).

\begin{definition}[Core chains]
\label{def:emod-core-chains}
Let $n\geq1$ and $k,p\geq0$.
Let $(\CoreCh_k)_p$ be the set of pairs $(\mathbf B,E)$ consisting of a moving box chain $\mathbf B=(B_0\boxin\cdots\boxin B_k)\in(\operatorname{BoxCh}_k)_p$ (\lk{construction.17.1.15}{Construction\nobreakspace 17.1.15\null }) and an escape family $E\in\Past^+(\FlagR{n}\times\DSt{k}\times\Delta^p)$ (\lk{definition.13.6.4}{Definition\nobreakspace 13.6.4\null }) satisfying the three conditions below, where every restriction to a face $\Delta^{[m,k]}$ or vertex $\{e_m\}$ of $\DSt{k}$ is taken in the component-refined sense (\lk{definition.13.2.9}{Definition\nobreakspace 13.2.9\null }) and $E\|_{B_m\times\Delta^{[m,k]}}$ denotes the face-refined restriction (\lk{notation.17.1.16}{Notation\nobreakspace 17.1.16\null }):
\begin{enumerate}[label=\textup{(\arabic*)}, leftmargin=*]
  \item[\textup{(S-Box)}]\ilb{item:emod-core-chains-two-sided-box-strongness} \emph{Box restrictions.}
    For every $0\leq m\leq k$, $((B_0\boxin\cdots\boxin B_m),\,E\|_{B_m\times\Delta^{[m,k]}})\in(\sNest_{k-m,m})_p$ (\lk{definition.17.1.21}{Definition\nobreakspace 17.1.21\null }).
  \item[\textup{(S-Col)}]\ilb{item:emod-core-chains-collar} \emph{Collars on directed suffixes.}
    For every $0\leq m\leq k$, the moving box $B_m$ is fibrewise collared in $E|_{\R^n\times\Delta^{[m,k]}\times\Delta^p}$ with some positive width (\lk{definition.17.1.17}{Definition\nobreakspace 17.1.17\null }).
  \item[\textup{(S-Esc)}]\ilb{item:emod-core-chains-exterior-collar-exhaustion} \emph{Vertex continuations.}
    For every $0\leq m\leq k$, let $F_m=E\|_{B_m\times\{e_m\}}$.
    Then $E|_{\R^n\times\{e_m\}\times\Delta^p}=\operatorname{ext}(F_m)$ (\lk{construction.17.1.32}{Construction\nobreakspace 17.1.32\null }).
\end{enumerate}
External operators $\sigma\colon[p']\to[p]$ in $\Delta$ act by pullback along $\id\times\id\times\abs{\sigma}$, and injective directed operators $\varphi\colon[k']\to[k]$ in $\Delta_{\inj}$ act by
\[
  \varphi^*(\mathbf B,E)=\bigl((B_{\varphi(0)}\boxin\cdots\boxin B_{\varphi(k')}),\,(\id\times\abs{\varphi}\times\id)^*E\bigr).
\]
\end{definition}

\begin{lemma}[Directed operators preserve core chains]
\label{lem:emod-core-chain-functoriality}
Let $n\geq1$, let $\varphi\colon[k']\to[k]$ be injective, and let $(\mathbf B,E)\in(\CoreCh_k)_p$ (\lk{definition.19.2.1}{Definition\nobreakspace 19.2.1\null }).
Then $\varphi^*(\mathbf B,E)\in(\CoreCh_{k'})_p$, and $[k]\mapsto\CoreCh_k$ is a functor $\Delta_{\inj}^{\op}\to\sSet$.
\end{lemma}
\begin{proof}[prf:emod-core-chain-functoriality]
We check the directed operator $\varphi$ together with an external operator $\sigma\colon[p']\to[p]$.
Put $g=\abs{\varphi}\times\abs{\sigma}$, $B'_i=B_{\varphi(i)}\circ\abs{\sigma}$ for $0\leq i\leq k'$, and $E'=(\id\times g)^*E$.
Then $\mathbf B'=(B'_0\boxin\cdots\boxin B'_{k'})$ is a moving box chain (\lk{section*.2074}{Construction\nobreakspace 17.1.15\null \nobreakspace\textup{{\textup  {(1)}}\null }}).
The map $g$ sends the $i$th row into the $\varphi(i)$th row.
Since $E$ refines the rows and $\varphi$ is injective, $E'$ is the base change $g^*E$ (\lk{definition.13.3.2}{Definition\nobreakspace 13.3.2\null }), and it is an escape family (\lk{section*.1552}{Theorem\nobreakspace 13.9.1\null \nobreakspace\textup{{\textup  {(iii)}}\null }}).
Let $0\leq m'\leq k'$, put $m=\varphi(m')$, and define injections
\[
  \alpha\colon[k'-m']\to[k-m],\quad \alpha(j)=\varphi(m'+j)-m,
  \qquad
  \theta\colon[m']\to[m],\quad \theta(j)=\varphi(j).
\]

\emph{Condition~\textup{(S-Box)}.}
Every open face of $B'_{m'}$ over $\Delta^{[m',k']}\times\Delta^{p'}$ is the inverse image under $\id\times g$ of the corresponding open face of $B_m$ over $\Delta^{[m,k]}\times\Delta^p$.
Hence $E'\|_{B'_{m'}\times\Delta^{[m',k']}}$ is the base change of $E\|_{B_m\times\Delta^{[m,k]}}$ along $\abs{\alpha}\times\abs{\sigma}$ (\lk{section*.1381}{Lemma\nobreakspace 13.3.3\null \nobreakspace\textup{{\textup  {(i)}}\null }}).
Since $\theta(m')=m$, the operators $\alpha$, $\theta$, and $\sigma$ carry the simplex of~\textup{(S-Box)} for $(\mathbf B,E)$ at $m$ to the pair of~\textup{(S-Box)} for $(\mathbf B',E')$ at $m'$, which therefore lies in $(\sNest_{k'-m',m'})_{p'}$ (\lk{lemma.17.1.30}{Lemma\nobreakspace 17.1.30\null }).

\emph{Condition~\textup{(S-Col)}.}
Let $\eta>0$ be a width for~\textup{(S-Col)} at $m$.
For every face $(J,\epsilon)\in\cF_n$, every $j\in J$, and every $(t',q')\in\Delta^{[m',k']}\times\Delta^{p'}$, the map $\id\times g$ carries a segment in direction $x_j$ in $W_{J,\eta}^\epsilon(B'_{m'}(q'))\times\{(t',q')\}$ to the same segment in $W_{J,\eta}^\epsilon(B_m(\abs{\sigma}(q')))\times\{g(t',q')\}$, which lies in one member of $E|_{\R^n\times\Delta^{[m,k]}\times\Delta^p}$.
Being connected, the original segment lies in one member of $E'|_{\R^n\times\Delta^{[m',k']}\times\Delta^{p'}}$, so $B'_{m'}$ is fibrewise collared there with width $\eta$ (\lk{definition.17.1.17}{Definition\nobreakspace 17.1.17\null }, \lk{section*.2057}{Lemma\nobreakspace 17.1.7\null \nobreakspace\textup{{\textup  {(i)}}\null }}).

\emph{Condition~\textup{(S-Esc)}.}
Put $F_m=E\|_{B_m\times\{e_m\}}$, $F'_{m'}=E'\|_{B'_{m'}\times\{e_{m'}\}}$, and $h=\id_{\DSt{0}}\times\abs{\sigma}$.
The directed operator $0\mapsto0$ and the nesting operator $0\mapsto m$ carry the simplex of~\textup{(S-Box)} at $m$ to $((B_m),F_m)\in(\sNest_{0,0})_p$ (\lk{lemma.17.1.30}{Lemma\nobreakspace 17.1.30\null }).
Since $\abs{\varphi}(e_{m'})=e_m$, \lk{section*.1381}{Lemma\nobreakspace 13.3.3\null \nobreakspace\textup{{\textup  {(i)}}\null }}, \textup{(S-Esc)} at $m$, and \lk{lemma.17.1.40}{Lemma\nobreakspace 17.1.40\null } give
\[
  E'|_{\R^n\times\{e_{m'}\}\times\Delta^{p'}}
  =h^*\bigl(E|_{\R^n\times\{e_m\}\times\Delta^p}\bigr)
  =h^*\operatorname{ext}(F_m)
  =\operatorname{ext}(h^*F_m)
  =\operatorname{ext}(F'_{m'}).
\]

\emph{Functoriality.}
Hence $(\mathbf B',E')\in(\CoreCh_{k'})_{p'}$, and the cases $\varphi=\id$ and $\sigma=\id$ show that each operator preserves core chains.
On moving box chains the operators act by selection of boxes and precomposition with $\abs{\sigma}$, and on families they act by base change along maps that compose strictly and commute with each other (\lk{section*.1384}{Lemma\nobreakspace 13.3.3\null \nobreakspace\textup{{\textup  {(iv)}}\null }}).
Identity operators fix $E$ because its members are connected.
Thus $\CoreCh_k$ is a simplicial set and $[k]\mapsto\CoreCh_k$ is a functor $\Delta_{\inj}^{\op}\to\sSet$.
\end{proof}

\begin{construction}[Staircase evaluation of a core chain]
\label{con:emod-core-chain-restriction}
Let $n\geq1$ and $k,p\geq0$, and let $(\alpha,\beta)\in(\mathrm{St}_k^{\mathrm{semi}})_{a,b}$ (\lk{construction.7.1.34}{Construction\nobreakspace 7.1.34\null }).
For $(\mathbf B,E)\in(\CoreCh_k)_p$ (\lk{definition.19.2.1}{Definition\nobreakspace 19.2.1\null }), define the \emph{restriction}
\[
  \mathrm{ev}_{k;(\alpha,\beta)}(\mathbf B,E)
  =\Bigl((B_{\beta(0)}\boxin\cdots\boxin B_{\beta(b)}),\,\bigl((\id\times\abs{\alpha}\times\id)^*E\bigr)\big\|_{B_{\beta(b)}}\Bigr),
\]
where $(\id\times\abs{\alpha}\times\id)^*E$ is the base change of $E$ along $\abs{\alpha}\times\id_{\Delta^p}$ (\lk{definition.13.3.2}{Definition\nobreakspace 13.3.2\null }), face-refined as in \lk{notation.17.1.16}{Notation\nobreakspace 17.1.16\null }.
\end{construction}

\begin{lemma}[Restrictions of core chains]
\label{lem:emod-core-chain-restriction}
Let $n\geq1$ and $k,p\geq0$, let $(\mathbf B,E)\in(\CoreCh_k)_p$, let $(\alpha,\beta)\in(\mathrm{St}_k^{\mathrm{semi}})_{a,b}$, and put $m=\beta(b)$.
Let $\alpha'\colon[a]\to[k-m]$ and $\beta'\colon[b]\hookrightarrow[m]$ be the maps with $\alpha(j)=m+\alpha'(j)$ and $\beta'(j)=\beta(j)$, and use \lk{construction.19.2.3}{Construction\nobreakspace 19.2.3\null }.
\begin{enumerate}[label=\textup{(\roman*)}]
  \item\ilb{item:emod-core-chain-restriction-strict-box-model}
    The pair $\mathrm{ev}_{k;(\alpha,\beta)}(\mathbf B,E)$ is the image of the simplex $((B_0\boxin\cdots\boxin B_m),\,E\|_{B_m\times\Delta^{[m,k]}})\in(\sNest_{k-m,m})_p$ of~\textup{(S-Box)} at $m$ under the directed operator $\alpha'$ followed by the nesting operator $\beta'$ (\lk{lemma.17.1.30}{Lemma\nobreakspace 17.1.30\null }).
    In particular, $\mathrm{ev}_{k;(\alpha,\beta)}(\mathbf B,E)\in(\sNest_{a,b})_p$.
  \item\ilb{item:emod-core-chain-restriction-naturality-restrictions}
    The maps $\mathrm{ev}_{k;(\alpha,\beta)}\colon\CoreCh_k\to\sNest_{a,b}$ are maps of simplicial sets.
    For $\mu\colon[a']\to[a]$ in $\Delta$ and $\nu\colon[b']\to[b]$ in $\Delta_{\inj}$, we have $\mathrm{ev}_{k;(\alpha\mu,\beta\nu)}=\nu^*\mu^*\mathrm{ev}_{k;(\alpha,\beta)}$.
    For injective $\varphi\colon[k']\to[k]$ and $(\alpha,\beta)\in(\mathrm{St}_{k'}^{\mathrm{semi}})_{a,b}$, we have $(\varphi\alpha,\varphi\beta)\in(\mathrm{St}_k^{\mathrm{semi}})_{a,b}$ and $\mathrm{ev}_{k';(\alpha,\beta)}\circ\varphi^*=\mathrm{ev}_{k;(\varphi\alpha,\varphi\beta)}$.
\end{enumerate}
\end{lemma}
\begin{proof}[prf:emod-core-chain-restriction]
All maps below fix $x$: directed operators act on $t$, external operators act on $q$, and nesting operators restrict to subchains and their terminal boxes.
On each row, base changes and restrictions to open faces are component pullbacks, and each open face of a pulled-back box is the inverse image of the corresponding open face.
Hence base changes compose and commute with face-refined restriction to boxes (\lk{section*.1381}{Lemma\nobreakspace 13.3.3\null \nobreakspace\textup{{\textup  {(i)}}\null }}, \lk{definition.13.3.2}{Definition\nobreakspace 13.3.2\null }).
For $r\leq r'$, every $B_r(q)$ is equal to $B_{r'}(q)$ or contained in its interior, so $(E\|_{B_{r'}})\|_{B_r}=E\|_{B_r}$.

\emph{Assertion~\lk{section*.2331}{\textup{{\textup  {(i)}}\null }}.}
Let $\iota_m\colon[k-m]\to[k]$ send $j\mapsto m+j$, so that $\abs{\iota_m}$ identifies $\DSt{k-m}$ with the face $\Delta^{[m,k]}$ and $\alpha=\iota_m\circ\alpha'$.
The family of the~\textup{(S-Box)} simplex at $m$ is the base change of $E$ along $\abs{\iota_m}$, face-refined on $B_m$.
The directed operator $\alpha'$ acts by base change along $\abs{\alpha'}$, giving $\bigl((\id\times\abs{\alpha}\times\id)^*E\bigr)\big\|_{B_m}$ because $\abs{\alpha}=\abs{\iota_m}\circ\abs{\alpha'}$.
The nesting operator $\beta'$ then restricts to the subchain $B_{\beta(0)}\boxin\cdots\boxin B_{\beta(b)}$ and to $B_{\beta(b)}=B_m$, giving $\mathrm{ev}_{k;(\alpha,\beta)}(\mathbf B,E)$.
Both operators preserve $\sNest$ (\lk{lemma.17.1.30}{Lemma\nobreakspace 17.1.30\null }).

\emph{Assertion~\lk{section*.2332}{\textup{{\textup  {(ii)}}\null }}.}
External operators act by pullback along $\abs{\sigma}$ on $\Delta^p$, which commutes with base change on $\DSt{k}$ and with face-refined restriction to boxes.
The pair $\nu^*\mu^*\mathrm{ev}_{k;(\alpha,\beta)}(\mathbf B,E)$ has the boxes $B_{\beta\nu(0)}\boxin\cdots\boxin B_{\beta\nu(b')}$ and the family $(\id\times\abs{\mu}\times\id)^*(\id\times\abs{\alpha}\times\id)^*E$ face-refined on $B_{\beta\nu(b')}$, which equals $\mathrm{ev}_{k;(\alpha\mu,\beta\nu)}(\mathbf B,E)$.
For injective $\varphi\colon[k']\to[k]$, the map $\varphi\beta$ is injective and satisfies $\varphi\beta(b)\leq\varphi\alpha(0)$ because $\varphi$ is monotone.
The pair $\mathrm{ev}_{k';(\alpha,\beta)}(\varphi^*(\mathbf B,E))$ has the boxes $B_{\varphi\beta(0)}\boxin\cdots\boxin B_{\varphi\beta(b)}$ and the family $(\id\times\abs{\alpha}\times\id)^*(\id\times\abs{\varphi}\times\id)^*E$ face-refined on $B_{\varphi\beta(b)}$ (\lk{definition.19.2.1}{Definition\nobreakspace 19.2.1\null }), which equals $\mathrm{ev}_{k;(\varphi\alpha,\varphi\beta)}(\mathbf B,E)$.
\end{proof}

\begin{construction}[The core-chain zigzag]
\label{con:emod-core-chain-zigzag}
Let $n\geq1$.
The \emph{semi-simplicial space of core chains} is the external realization $\abs{\CoreCh_\bullet}\in\Fun(\Delta_{\inj}^{\op},\Spa)$ of the functor of \lk{lemma.19.2.2}{Lemma\nobreakspace 19.2.2\null }.
\begin{enumerate}[label=\textup{(\arabic*)}]
  \item\ilb{item:emod-core-chain-zigzag-staircase-evaluation-strict}
    For every $k\geq0$ and every $(\alpha,\beta)\in(\mathrm{St}_k^{\mathrm{semi}})_{a,b}$ (\lk{construction.7.1.34}{Construction\nobreakspace 7.1.34\null }), we use the restriction map $\mathrm{ev}_{k;(\alpha,\beta)}\colon\CoreCh_k\to\sNest_{a,b}$ of \lk{construction.19.2.3}{Construction\nobreakspace 19.2.3\null }.
The box restrictions of \lk{section*.2327}{Definition\nobreakspace 19.2.1\null \nobreakspace\textup{\textup  {(S-Box)}\null }} put its image in $\sNest_{a,b}$ by \lk{section*.2331}{Lemma\nobreakspace 19.2.4\null \nobreakspace\textup{{\textup  {(i)}}\null }}.
  \item\ilb{item:emod-core-chain-zigzag-first-projection}
    The map $\pi_{\mathrm{Stair}}$ is the composite in $\Fun(\Delta_{\inj}^{\op},\Spa)$
    \begin{equations*}[rL]
      \pi_{\mathrm{Stair}}\colon\abs{\CoreCh_\bullet}
      &\longrightarrow
      \Map_{\Fun(\Delta^{\op}\times\Delta_{\inj}^{\op},\Spa)}
        \bigl(\mathrm{St}_\bullet^{\mathrm{semi}},\,\abs{\sNest}\bigr)\\
      &\xleftarrow{\;\simeq\;}
      \Stair(\NestR{n})\big|_{\Delta_{\inj}^{\op}}
    \end{equations*}
    formed by realizing the natural transformation sending $(\mathbf B,E)$ to the family $(\mathrm{ev}_{k;(\alpha,\beta)}(\mathbf B,E))_{(\alpha,\beta)}$ (\lk{section*.2332}{Lemma\nobreakspace 19.2.4\null \nobreakspace\textup{{\textup  {(ii)}}\null }}) and composing with the inverse of the equivalence of \lk{lemma.17.3.26}{Lemma\nobreakspace 17.3.26\null }.
  \item\ilb{item:emod-core-chain-zigzag-escape-family-projection}
    The strict projection $\pi_{\mathrm{Esc}}\colon\CoreCh_k\to\Past^+(\FlagR{n}\times\DSt{k}\times\Delta^\bullet)$, $(\mathbf B,E)\mapsto E$, realizes to $\pi_{\mathrm{Esc}}\colon\abs{\CoreCh_\bullet}\to\PastR[+]{n}|_{\Delta_{\inj}^{\op}}$ in $\Fun(\Delta_{\inj}^{\op},\Spa)$.
\end{enumerate}
Together they form the \emph{core-chain zigzag} in $\Fun(\Delta_{\inj}^{\op},\Spa)$:
\[
  \PastR[+]{n}\big|_{\Delta_{\inj}^{\op}}
  \xleftarrow{\;\pi_{\mathrm{Esc}}\;}
  \abs{\CoreCh_\bullet}
  \xrightarrow{\;\pi_{\mathrm{Stair}}\;}
  \Stair(\NestR{n})\big|_{\Delta_{\inj}^{\op}}.
\]
We write $\pi_{\mathrm{Stair},k}$ and $\pi_{\mathrm{Esc},k}$ for their components in degree~$k$.
\end{construction}

\begin{definition}[Fixed-cube core chains]
\label{def:emod-fixed-cube-core-chains}
Let $n\geq1$ and $d,k\geq0$.
Write $\CoreCh_k^{\mathrm{fix},d}\subseteq\CoreCh_k$ for the subcomplex where $\mathbf B=(D_{d+1}\boxin\cdots\boxin D_{d+k+1})$ is constant (\lk{notation.17.1.2}{Notation\nobreakspace 17.1.2\null }), regarded as a simplicial set of escape families $E$, and put $\CoreCh_k^{\mathrm{fix}}=\CoreCh_k^{\mathrm{fix},0}$.
Write $\mathrm{St}_k^{\mathrm{fix},d}\in\sSet$ for the simplicial set whose $p$-simplices are the tuples $\mathbf A=(A^{(0)},\ldots,A^{(k)})$ with $A^{(m)}\in\Norm_{n,k-m,p}$ on $D_{d+m+1}\times\DSt{[m,k]}\times\Delta^p$ such that, for every $0\leq m\leq k$, the cubes $D_{d+1},\ldots,D_{d+m}$ are collared in $A^{(m)}$ (\lk{definition.17.1.6}{Definition\nobreakspace 17.1.6\null }) and, for every $0\leq m<k$, $d_0A^{(m)}=A^{(m+1)}\|_{D_{d+m+1}}$.
At $d=0$, $\mathrm{St}_k^{\mathrm{fix},0}=\mathrm{St}_k^{\mathrm{fix}}$ (\lk{construction.17.3.25}{Construction\nobreakspace 17.3.25\null }).
\end{definition}

\begin{construction}[The fixed-cube staircase projection]
\label{con:emod-fixed-cube-projection}
Let $n\geq1$ and $d,k\geq0$, and use \lk{definition.19.2.6}{Definition\nobreakspace 19.2.6\null }.
Define the simplicial map
\[
  \pi_{\mathrm{Stair},k}^{\mathrm{fix}}\colon\CoreCh_k^{\mathrm{fix},d}\longrightarrow\mathrm{St}_k^{\mathrm{fix},d},
  \qquad
  E\longmapsto\bigl(E\|_{D_{d+m+1}\times\Delta^{[m,k]}}\bigr)_{m=0}^k.
\]
\end{construction}

\begin{convention}[Core chains in dimension zero]
\label{conv:emod-dimension-zero}
For $n=0$ and all $k,p\geq0$, we put $(\CoreCh_k)_p=(\CoreCh_k^{\mathrm{fix}})_p=\ast$ and $\operatorname{BoxCh}_k=\Chart_k^{\mathrm{box}}=\Delta^0$, and we let $\pi_{\mathrm{Esc}}$, $\pi_{\mathrm{Stair}}$, $\pi_{\mathrm{Stair},k}^{\mathrm{fix}}$, and the projections to $\operatorname{BoxCh}_k$ be the unique maps to the terminal objects $\PastR[+]{0}|_{\Delta_{\inj}^{\op}}$, $\Stair(\NestR{0})|_{\Delta_{\inj}^{\op}}$, $\mathrm{St}_k^{\mathrm{fix}}$, and $\Delta^0$, respectively.
\end{convention}

\begin{lemma}[Vertex continuations are detected on fibres]
\label{lem:emod-core-chain-vertex-fibres}
Let $n\geq1$ and $k,p\geq0$, let $\mathbf B=(B_0\boxin\cdots\boxin B_k)\in(\operatorname{BoxCh}_k)_p$ and $E\in\Past^+(\FlagR{n}\times\DSt{k}\times\Delta^p)$, and suppose that $(\mathbf B,E)$ satisfies~\textup{(S-Col)} (\lk{section*.2328}{Definition\nobreakspace 19.2.1\null \nobreakspace\textup{\textup  {(S-Col)}\null }}).
Then $(\mathbf B,E)\in(\CoreCh_k)_p$ (\lk{definition.19.2.1}{Definition\nobreakspace 19.2.1\null }) if and only if, for every $0\leq m\leq k$, every $q\in\Delta^p$, and every $x\in\R^n$, the points $x$ and $\clamp_{B_m(q)}(x)$ lie in one member of the fibre of $E$ at $(e_m,q)$.
\end{lemma}
\begin{proof}[prf:emod-core-chain-vertex-fibres]
Fix $0\leq m\leq k$, and put $U=E|_{\R^n\times\Delta^{[m,k]}\times\Delta^p}$ and $V=E|_{\R^n\times\{e_m\}\times\Delta^p}$.
Both are flagged-stratified families (\lk{section*.1550}{Theorem\nobreakspace 13.9.1\null \nobreakspace\textup{{\textup  {(i)}}\null }}).

\emph{Condition~\textup{(S-Box)}.}
Let $0\leq r\leq m$.
By~\textup{(S-Col)} at $r$, every segment that tests the collar of $B_r$ over a point of $\Delta^{[m,k]}\times\Delta^p$ lies in one member of $E|_{\R^n\times\Delta^{[r,k]}\times\Delta^p}$, hence in one member of $U$ because it is connected (\lk{section*.2057}{Lemma\nobreakspace 17.1.7\null \nobreakspace\textup{{\textup  {(i)}}\null }}).
Thus $B_0,\ldots,B_m$ are fibrewise collared in $U$ with a common width, and in the same way $B_m$ is fibrewise collared in $V$.
By \lk{section*.2089}{Lemma\nobreakspace 17.1.29\null \nobreakspace\textup{{\textup  {(ii)}}\null }}, \textup{(S-Box)} holds at $m$, and $((B_m),V\|_{B_m})\in(\sNest_{0,0})_p$.

\emph{Condition~\textup{(S-Esc)}.}
Put $V'=\operatorname{ext}(V\|_{B_m})$.
Then $B_m$ is fibrewise collared in $V'$ (\lk{section*.2093}{Lemma\nobreakspace 17.1.33\null \nobreakspace\textup{{\textup  {(ii)}}\null }}), $V'$ is clamp-invariant beyond $B_m$ (\lk{section*.2103}{Lemma\nobreakspace 17.1.39\null \nobreakspace\textup{{\textup  {(i)}}\null }}), and $V'\|_{B_m}=V\|_{B_m}$ (\lk{construction.17.1.32}{Construction\nobreakspace 17.1.32\null }).
If~\textup{(S-Esc)} holds at $m$, then $V=V'$ is clamp-invariant beyond $B_m$.
Conversely, if $V$ is clamp-invariant beyond $B_m$, then $V=V'$ by \lk{lemma.17.1.38}{Lemma\nobreakspace 17.1.38\null }, which is~\textup{(S-Esc)} at $m$.

\emph{Clamp-invariance on fibres.}
Let $q\in\Delta^p$ and $x\in\R^n$, and put $c=\clamp_{B_m(q)}(x)$.
All points of the segment from $x$ to $c$ have clamp $c$.
If $V$ is clamp-invariant beyond $B_m$, then this segment lies over $q$ in one member of $V$ and, being connected, in one member of the fibre of $V$ at $q$.
Conversely, every member of this fibre lies in one member of $V$.
Hence $V$ is clamp-invariant beyond $B_m$ if and only if the condition of the lemma holds at $m$.
\end{proof}

\begin{lemma}[Fixed-cube equivalence for core chains]
\label{lem:emod-core-chains-fixed-cube}
Let $n,k\geq0$, and use \lk{definition.19.2.6}{Definition\nobreakspace 19.2.6\null }, \lk{construction.19.2.7}{Construction\nobreakspace 19.2.7\null }, and \lk{convention.19.2.8}{Convention\nobreakspace 19.2.8\null }.
Then $\CoreCh_k^{\mathrm{fix}}$ and $\CoreCh_k$ are Kan complexes with
\[
  \CoreCh_k\mathop{\times}_{\operatorname{BoxCh}_k}\Chart_k^{\mathrm{box}}\;\cong\;\Chart_k^{\mathrm{box}}\times\CoreCh_k^{\mathrm{fix}},
\]
and the inclusion $\CoreCh_k^{\mathrm{fix}}\xrightarrow{\simeq}\CoreCh_k$ is a weak equivalence fitting into a commutative square in $\Spa$
\[
  \begin{tikzcd}[column sep=large]
    \abs{\CoreCh_k^{\mathrm{fix}}} \arrow[r,"\simeq"] \arrow[d,"\abs{\pi_{\mathrm{Stair},k}^{\mathrm{fix}}}"'] & \abs{\CoreCh_k} \arrow[d,"\pi_{\mathrm{Stair},k}"] \\
    \abs{\mathrm{St}_k^{\mathrm{fix}}} \arrow[r,"\text{\lk{lemma.17.3.26}{Lemma\nobreakspace 17.3.26\null }}"',"\simeq"] & \Stair(\NestR{n})_k .
  \end{tikzcd}
\]
\end{lemma}
\begin{proof}[prf:emod-core-chains-fixed-cube]
For $n=0$, every complex is $\Delta^0$ (\lk{convention.19.2.8}{Convention\nobreakspace 19.2.8\null }, \lk{construction.17.3.25}{Construction\nobreakspace 17.3.25\null }).
Assume $n\geq1$.

\emph{Step~1: pullback along a chart extension preserves and detects core chains.}
Let $\mathbf B=(B_0\boxin\cdots\boxin B_k)\in(\operatorname{BoxCh}_k)_p$, let $\phi\in(\Chart_k^{\mathrm{box}})_p$ lift $\mathbf B$, and let $E\in\Past^+(\FlagR{n}\times\DSt{k}\times\Delta^p)$.
Set $\widehat\Phi(y,t,q)=(\operatorname{ext}_1(\phi)(y,q),t,q)$ (\lk{construction.17.1.18}{Construction\nobreakspace 17.1.18\null }).
By \lk{lemma.17.1.19}{Lemma\nobreakspace 17.1.19\null }, $\operatorname{ext}_1(\phi)$ is a coordinatewise PL flag automorphism of $\R^n\times\Delta^p$ over $\Delta^p$ satisfying, for every $q\in\Delta^p$ and every $0\leq m\leq k$,
\[
  \clamp_{B_m(q)}\circ\operatorname{ext}_1(\phi)(-,q)=\operatorname{ext}_1(\phi)(-,q)\circ\clamp_{D_{m+1}}.
\]
By \lk{lemma.18.1.15}{Lemma\nobreakspace 18.1.15\null }, $\widehat\Phi^*E\in\Past^+(\FlagR{n}\times\DSt{k}\times\Delta^p)$.
For every $0\leq m\leq k$, $B_m$ is fibrewise collared in $E|_{\R^n\times\Delta^{[m,k]}\times\Delta^p}$ if and only if $D_{m+1}$ is collared in $\widehat\Phi^*E|_{\R^n\times\Delta^{[m,k]}\times\Delta^p}$ (\lk{section*.2086}{Lemma\nobreakspace 17.1.28\null \nobreakspace\textup{{\textup  {(ii)}}\null }}).
The fibre of $\widehat\Phi^*E$ at $(e_m,q)$ is the pullback of the fibre of $E$ at $(e_m,q)$ along the homeomorphism $\operatorname{ext}_1(\phi)(-,q)$ (\lk{section*.1381}{Lemma\nobreakspace 13.3.3\null \nobreakspace\textup{{\textup  {(i)}}\null }}), which intertwines the two clamping maps.
By \lk{lemma.19.2.9}{Lemma\nobreakspace 19.2.9\null }, $(\mathbf B,E)\in(\CoreCh_k)_p$ if and only if $\widehat\Phi^*E\in(\CoreCh_k^{\mathrm{fix}})_p$.

\emph{Step~2: the charted product decomposition.}
The extension $\operatorname{ext}_1$ commutes with external operators (\lk{construction.17.1.18}{Construction\nobreakspace 17.1.18\null }).
By Step~1, $((\mathbf B,E),\phi)\mapsto(\phi,\widehat\Phi^*E)$ therefore defines an isomorphism of simplicial sets
\[
  \CoreCh_k\mathop{\times}_{\operatorname{BoxCh}_k}\Chart_k^{\mathrm{box}}\xrightarrow{\;\cong\;}\Chart_k^{\mathrm{box}}\times\CoreCh_k^{\mathrm{fix}},
\]
with inverse $(\phi,E')\mapsto((\mathbf B(\phi),(\widehat\Phi^{-1})^*E'),\phi)$, where $\mathbf B(\phi)$ is the moving box chain lifted by $\phi$.

\emph{Step~3: $\CoreCh_k^{\mathrm{fix}}$ is a Kan complex.}
Let $E_K$ be a horn $\Lambda_i^p\to\CoreCh_k^{\mathrm{fix}}$.
Its pullback $E^R\in\Past^+(\FlagR{n}\times\DSt{k}\times\Delta^p)$ along the PL horn retraction $R\colon\Delta^p\to\abs{\Lambda_i^p}$ extends $E_K$ (\lk{lemma.18.4.1}{Lemma\nobreakspace 18.4.1\null }).
The fibre of $E^R$ at $(t,q)$ is the fibre at $(t,R(q))$ of the family that $E_K$ prescribes on a facet containing $R(q)$ (\lk{section*.1381}{Lemma\nobreakspace 13.3.3\null \nobreakspace\textup{{\textup  {(i)}}\null }}).
Hence $D_{m+1}$ is collared in $E^R$ over $\Delta^{[m,k]}\times\Delta^p$ with the minimum of its collar widths on the facets (\lk{lemma.17.1.11}{Lemma\nobreakspace 17.1.11\null }), and $E^R$ satisfies the fibre condition of \lk{lemma.19.2.9}{Lemma\nobreakspace 19.2.9\null } at every $(e_m,q)$ because each prescribed family does.
By \lk{lemma.19.2.9}{Lemma\nobreakspace 19.2.9\null }, $E^R\in(\CoreCh_k^{\mathrm{fix}})_p$, so $\CoreCh_k^{\mathrm{fix}}$ is a Kan complex.

\emph{Step~4: $\CoreCh_k$ is a Kan complex and the inclusion is a weak equivalence.}
Since $\Chart_k^{\mathrm{box}}\to\operatorname{BoxCh}_k$ is a trivial Kan fibration between contractible Kan complexes (\lk{lemma.17.1.26}{Lemma\nobreakspace 17.1.26\null }), its pullback $\CoreCh_k\times_{\operatorname{BoxCh}_k}\Chart_k^{\mathrm{box}}\to\CoreCh_k$ is a trivial Kan fibration (\lk{proposition.A.9.10}{Proposition\nobreakspace A.9.10\null }).
By Steps~2 and~3, $\CoreCh_k\times_{\operatorname{BoxCh}_k}\Chart_k^{\mathrm{box}}\cong\Chart_k^{\mathrm{box}}\times\CoreCh_k^{\mathrm{fix}}$ is a Kan complex, and horns in $\CoreCh_k$ lift to it, so $\CoreCh_k$ is a Kan complex.
The identity chart defines a section $\CoreCh_k^{\mathrm{fix}}\to\Chart_k^{\mathrm{box}}\times\CoreCh_k^{\mathrm{fix}}$ of the projection, which is a weak equivalence because $\Chart_k^{\mathrm{box}}$ is contractible.
Its composite with the trivial Kan fibration to $\CoreCh_k$ is the inclusion $\CoreCh_k^{\mathrm{fix}}\to\CoreCh_k$, which is therefore a weak equivalence.

\emph{Step~5: the square commutes.}
We compare the two composites in the mapping space of \lk{lemma.17.3.26}{Lemma\nobreakspace 17.3.26\null }.
For $0\leq m\leq k$, the evaluation of $E\in\CoreCh_k^{\mathrm{fix}}$ at the generator of the representable $\Delta^{[m,k]}\boxtimes\Delta_{\inj}^{[0,m]}$ of \lk{lemma.7.1.35}{Lemma\nobreakspace 7.1.35\null } is $\bigl((D_1\boxin\cdots\boxin D_{m+1}),\,E\|_{D_{m+1}\times\Delta^{[m,k]}}\bigr)$ (\lk{construction.19.2.3}{Construction\nobreakspace 19.2.3\null }), whose family is the $m$th entry of $\pi_{\mathrm{Stair},k}^{\mathrm{fix}}(E)$ (\lk{construction.19.2.7}{Construction\nobreakspace 19.2.7\null }).
These evaluations are strictly natural (\lk{section*.2332}{Lemma\nobreakspace 19.2.4\null \nobreakspace\textup{{\textup  {(ii)}}\null }}), so the two composites agree (\lk{section*.2335}{Construction\nobreakspace 19.2.5\null \nobreakspace\textup{{\textup  {(2)}}\null }}).
\end{proof}

\section{Forgetting the escape family}\label{sec:emod-forget-escape}

We show that $\pi_{\mathrm{Stair}}$ is a levelwise equivalence by gluing a section over staircase simplices of uniform collar width (\lk{construction.19.3.5}{Construction\nobreakspace 19.3.5\null }, \lk{lemma.19.3.6}{Lemma\nobreakspace 19.3.6\null }) and deforming every fixed-cube core chain onto it (\lk{lemma.19.3.7}{Lemma\nobreakspace 19.3.7\null }).

\begin{notation}[Gluing radii]
\label{not:emod-gluing-radii}
Let $\eta_0\in(0,1/4)$.
For every integer $j\geq1$, put
\[
  a_j'=j+\tfrac14\eta_0<b_j'=j+\tfrac38\eta_0<b_j''=j+\tfrac12\eta_0<b_j=j+\tfrac58\eta_0,
\]
write $\psi_j=\psi_{a_j',b_j'}$ and $\psi_j^n=\psi_{a_j',b_j'}^n$ (\lk{construction.19.1.4}{Construction\nobreakspace 19.1.4\null }), and let $\chi_j\colon[0,\infty)\to[0,1]$ be the PL function equal to $0$ on $[0,b_j']$, affine on $[b_j',b_j'']$, and $1$ on $[b_j'',\infty)$.
\end{notation}

\begin{construction}[Gluing a collared core to an outer family]
\label{con:emod-core-gluing}
Let $n\geq1$, $k\geq1$, $d\geq0$, and $\eta_0\in(0,1/4)$, and let $P$ be a parameter polytope (\lk{definition.11.2.39}{Definition\nobreakspace 11.2.39\null }); we use \lk{notation.19.1.1}{Notation\nobreakspace 19.1.1\null } and \lk{notation.19.3.1}{Notation\nobreakspace 19.3.1\null } with $j=d+1$.
Let $A\in\Norm_{n,k}(P)$ be a normal family on $D_{d+1}$ with collar width $\eta_0$ (\lk{definition.17.1.5}{Definition\nobreakspace 17.1.5\null }), and let $\mu\colon[0,1]\times P\to[0,1]$ be PL with $u\leq\mu(u,p)\leq1$.
On $\{T_1>0\}\times P$, and for $r\geq0$, put
\[
  \mu_\sharp(T_1,T_{>1},p)=\bigl(\mu(T_1,p),T_{>1},p\bigr),
  \qquad
  \tau(r,T_1,p)=\min\bigl\{\mu(T_1,p),\,T_1+\chi_{d+1}(\psi_{d+1}(r,T_1))\bigr\}.
\]
Let $E_{\mathrm{out}}$ be as in one of the following cases:
\begin{enumerate}[label=\textup{(\arabic*)}]
  \item\ilb{item:emod-core-gluing-prescribed-directed-tail}
    $\mu\equiv1$, and $E_{\mathrm{out}}\in\Past^+(\FlagR{n}\times\DSt{[1,k]}\times P)$ agrees with $\operatorname{ext}(A)|_{\Delta^{[1,k]}\times P}$ on $D_{b_{d+1}}\times\Delta^{[1,k]}\times P$ (\lk{construction.17.1.12}{Construction\nobreakspace 17.1.12\null }); we regard $\mu_\sharp(T_1,T_{>1},p)=(1,T_{>1},p)$ as a map to $\Delta^{[1,k]}\times P$.
  \item\ilb{item:emod-core-gluing-complete-directed-base}
    $E_{\mathrm{out}}\in\Past^+(\FlagR{n}\times\DSt{k}\times P)$ agrees with $\operatorname{ext}(A)$ on $D_{b_{d+1}}\times\DSt{k}\times P$.
\end{enumerate}
On $\R^n\times\{T_1>0\}\times P$, writing $r=\norm{x}_\infty$ and $t=(T_1,T_{>1})$, define
\begin{equations*}[rL]
  \Psi_{\mathrm{mid}}(x,t,p)&=\bigl(x,\,(\tau(r,T_1,p),T_{>1}),\,p\bigr),\\
  \Psi_{\mathrm{out}}(x,t,p)&=\bigl(\psi_{d+1}^n(x,T_1),\,\mu_\sharp(t,p)\bigr).
\end{equations*}
The family $\operatorname{Glue}(A,E_{\mathrm{out}},\mu)$ on $\R^n\times\DSt{k}\times P$ is given on three overlapping open regions by
\[
  \operatorname{Glue}(A,E_{\mathrm{out}},\mu)=
  \left\{\begin{equations*}[l'l][t]
    \operatorname{ext}(A), & \psi_{d+1}(r,T_1)<b_{d+1}',\\
    \Psi_{\mathrm{mid}}^*\operatorname{ext}(A), & a_{d+1}'<\psi_{d+1}(r,T_1)<b_{d+1}\text{ and }T_1>0,\\
    \Psi_{\mathrm{out}}^*E_{\mathrm{out}}, & \psi_{d+1}(r,T_1)>b_{d+1}''\text{ and }T_1>0.
  \end{equations*}\right.
\]
\end{construction}

\begin{lemma}[Gluing a collared core to an outer escape family]
\label{lem:emod-collar-ramp-gluing}
Let $n,k\geq1$, $d\geq0$, $\eta_0\in(0,1/4)$, $P$, $A$, $\mu$, and $E_{\mathrm{out}}$ be as in \lk{construction.19.3.2}{Construction\nobreakspace 19.3.2\null }.
Then the three pieces agree on overlaps and glue to a unique object $G=\operatorname{Glue}(A,E_{\mathrm{out}},\mu)$ of $\PLStrat$, and:
\begin{enumerate}[label=\textup{(\roman*)}]
  \item\ilb{item:emod-collar-ramp-gluing-glued-object-escape-family}
    $G\in\Past^+(\FlagR{n}\times\DSt{k}\times P)$;
  \item\ilb{item:emod-collar-ramp-gluing-agreement-core-prescribed-tail}
    $G=\operatorname{ext}(A)$ on $D_{a_{d+1}'}\times\DSt{k}\times P$ and on $\R^n\times\{e_0\}\times P$, and $G=E_{\mathrm{out}}$ on $\Delta^{[1,k]}\times P$;
  \item\ilb{item:emod-collar-ramp-gluing-glued-core-box}
    $D_{d+1}$ is collared in $G$ with two-sided normal collar width $\tfrac14\eta_0$ (\lk{definition.17.1.6}{Definition\nobreakspace 17.1.6\null }).
\end{enumerate}
\end{lemma}
\begin{proof}[prf:emod-collar-ramp-gluing]
Write $\psi=\psi_{d+1}$, $a'=a_{d+1}'$, $b'=b_{d+1}'$, $b''=b_{d+1}''$, $b=b_{d+1}$, $\chi=\chi_{d+1}$, and $E_{\mathrm{in}}=\operatorname{ext}(A)$.
Since $A$ has collar width $\eta_0$, $E_{\mathrm{in}}\in\Past(\FlagR{n}\times\DSt{k}\times P)$ with end radius $R=d+1-\eta_0>0$ (\lk{section*.2072}{Lemma\nobreakspace 17.1.14\null \nobreakspace\textup{{\textup  {(ii)}}\null }}), so $E_{\mathrm{in}}$ is an escape family (\lk{theorem.13.10.4}{Theorem\nobreakspace 13.10.4\null }).

\emph{Step~1: the three pieces agree on overlaps.}
On $\{a'<\psi<b',\ T_1>0\}$, $\chi=0$ and $T_1\leq\mu(T_1,p)$ give $\tau=T_1$, so $\Psi_{\mathrm{mid}}=\id$ and the first two pieces agree.
On $\{b''<\psi<b,\ T_1>0\}$, $\chi=1$ gives $\tau=\mu(T_1,p)$.
There $y=\psi^n(x,T_1)$ lies in $D_b$, where $E_{\mathrm{out}}$ agrees with $E_{\mathrm{in}}$, and $\clamp_{D_{d+1}}(y)=\clamp_{D_{d+1}}(x)$ (\lk{lemma.19.1.7}{Lemma\nobreakspace 19.1.7\null }).
Moving $x$ and $y$ to this common clamp one coordinate at a time changes only coordinates of absolute value greater than $R$, so $(x,\mu_\sharp(t,p))$ and $(y,\mu_\sharp(t,p))$ lie in one stratum of $E_{\mathrm{in}}$.
Hence every stratum of $E_{\mathrm{in}}$ has the same preimage under $\Psi_{\mathrm{mid}}$ and $\Psi_{\mathrm{out}}$, and the second and third pieces agree.

\emph{Step~2: each piece is a coordinate-flag row germ.}
Consider the open sets
\begin{equations*}[rL]
  U_{\mathrm{in}}&=\{\psi(r,T_1)<b'\},\\
  \Omega_{\mathrm{mid}}&=\{a'<\psi(r,T_1)<b,\ T_1>0\},\\
  U_{\mathrm{out}}&=\{\psi(r,T_1)>b'',\ T_1>0\},\\
  \Omega_+&=\R^n\times\{T_1>0\}\times P.
\end{equations*}
Both $\Omega_{\mathrm{mid}}$ and $U_{\mathrm{out}}$ lie in $\Omega_+$.
The three sets $U_{\mathrm{in}}$, $\Omega_{\mathrm{mid}}$, and $U_{\mathrm{out}}$ cover $\R^n\times\DSt{k}\times P$ because $\psi(r,0)<b'$ everywhere (\lk{lemma.19.1.6}{Lemma\nobreakspace 19.1.6\null }).
\begin{enumerate}[label=\textup{(\arabic*)}]
  \item On $U_{\mathrm{in}}$, $E_{\mathrm{in}}|_{U_{\mathrm{in}}}$ is a coordinate-flag row germ (\lk{section*.1467}{Lemma\nobreakspace 13.4.45\null \nobreakspace\textup{{\textup  {(ii)}}\null }}).
  \item The map $\Psi_{\mathrm{mid}}$ is PL on $\Omega_{\mathrm{mid}}$ (\lk{lemma.19.1.6}{Lemma\nobreakspace 19.1.6\null }).
  Fix $e'_0=(x_0,t_0,p_0)\in\Omega_{\mathrm{mid}}$ with $t_0\in\Row_j^k$ ($j\geq1$), and let $a\in\{0,\ldots,n\}$ be the relative spatial dimension of the stratum of $E_{\mathrm{in}}$ at $\Psi_{\mathrm{mid}}(e'_0)=(x_0,s_0,p_0)$; put $c=n-a$.
  Since $\tau\geq T_1>0$ and $T_{>1}$ is unchanged, $s_0\in\Row_j^k$.
  In the cumulative row-reduction coordinates of \lk{construction.13.4.6}{Construction\nobreakspace 13.4.6\null } (with $0<\delta<T_j(t_0)\leq T_j(s_0)$), $\Psi_{\mathrm{mid}}$ fixes $x$, $p$, and $\nu=T_{>j}\in\DCone_{k-j}^{\mathrm{cum}}$ while sending $\tau'=(T_1,\ldots,T_j)\in P_{\mathrm{row}}$ to $(\tau(r,T_1,p),T_2,\ldots,T_j)\in P_{\mathrm{row}}$.
  By \lk{section*.1514}{Lemma\nobreakspace 13.6.10\null \nobreakspace\textup{{\textup  {(i)}}\null }}, $\abs{x_{0,i}}\leq R$ for every $1\leq i\leq c$, whereas $\psi(\norm{x_0}_\infty,T_1(t_0))>a'$ forces $\norm{x_0}_\infty>a'>R$ (\lk{section*.2293}{Lemma\nobreakspace 19.1.5\null \nobreakspace\textup{{\textup  {(i)}}\null }}, \lk{lemma.19.1.6}{Lemma\nobreakspace 19.1.6\null }).
  Hence $\norm{x}_\infty=\norm{\last_a x}_\infty$ near $x_0$, so $\tau(r,T_1,p)$ is a PL function of $(\last_a x,p,\tau')$ alone. By \lk{section*.1480}{Lemma\nobreakspace 13.5.6\null \nobreakspace\textup{{\textup  {(ii)}}\null }}, $\Psi_{\mathrm{mid}}$ is trailing on $\Omega_{\mathrm{mid}}$.
  By \lk{section*.1488}{Lemma\nobreakspace 13.5.9\null \nobreakspace\textup{{\textup  {(i)}}\null }}, $\Psi_{\mathrm{mid}}^*E_{\mathrm{in}}$ is a coordinate-flag row germ on $\Omega_{\mathrm{mid}}$.
  \item On $\Omega_+$, let $\Psi_{\mu}(x,t,p)=(x,\mu_\sharp(t,p))$, with codomain $\R^n\times\DSt{k-1}\times P$ via $\DSt{[1,k]}\cong\DSt{k-1}$ in case~\lk{section*.2339}{\textup{{\textup  {(1)}}\null }} and $\R^n\times\DSt{k}\times P$ in case~\lk{section*.2340}{\textup{{\textup  {(2)}}\null }}.
  For every $(x_0,t_0,p_0)\in\Omega_+$ with $t_0\in\Row_j^k$ ($j\geq1$), the inequality $\mu(T_1(t_0),p_0)\geq T_1(t_0)\geq T_j(t_0)>0$ places $\mu_\sharp(t_0,p_0)$ in $\Row_{j-1}^{k-1}\times P$ in case~\lk{section*.2339}{\textup{{\textup  {(1)}}\null }} and in $\Row_j^k\times P$ in case~\lk{section*.2340}{\textup{{\textup  {(2)}}\null }}, so $k-j$ is unchanged.
  In cumulative row-reduction coordinates (\lk{construction.13.4.6}{Construction\nobreakspace 13.4.6\null }), $\Psi_\mu$ fixes $x$, $p$, and $\nu=T_{>j}\in\DCone_{k-j}^{\mathrm{cum}}$. Its output row coordinate depends only on $T_{\leq j}$ and $p$, with $P_{\mathrm{row}}=\{0\}$ when $j=1$ in case~\lk{section*.2339}{\textup{{\textup  {(1)}}\null }}. By \lk{section*.1480}{Lemma\nobreakspace 13.5.6\null \nobreakspace\textup{{\textup  {(ii)}}\null }} with $I=\varnothing$, $\Psi_\mu$ is trailing for $E_{\mathrm{out}}$ on $\Omega_+$.
  Hence $\Psi_\mu^*E_{\mathrm{out}}$ is a coordinate-flag row germ on $\Omega_+$ (\lk{section*.1488}{Lemma\nobreakspace 13.5.9\null \nobreakspace\textup{{\textup  {(i)}}\null }}).
  The map $\Phi_1(x,t,p)=(\psi^n(x,T_1),t,p)$ is a coordinatewise PL homeomorphism of $\Omega_+$ over $\{T_1>0\}\times P$ (\lk{lemma.19.1.6}{Lemma\nobreakspace 19.1.6\null }), so $\Psi_{\mathrm{out}}^*E_{\mathrm{out}}=\Phi_1^*\Psi_\mu^*E_{\mathrm{out}}\in\PLStrat$ has unchanged rows and relative spatial dimensions (\lk{section*.1383}{Lemma\nobreakspace 13.3.3\null \nobreakspace\textup{{\textup  {(iii)}}\null }}).
  On every positive row $S=\Row_j^k\times P$ ($j\geq1$) and for every $0\leq b_\circ\leq n$, $\Phi_1|_S$ commutes with $(\last_{b_\circ},\pr_S)$ via a PL homeomorphism $\Phi_1^{(b_\circ)}|_S$ of $\R^{b_\circ}\times S$, given by $(z,t,p)\mapsto(\psi^{b_\circ}(z,T_1),t,p)$ for $b_\circ\geq1$ and by $\id_S$ for $b_\circ=0$.
  Conjugating row charts (\lk{definition.13.2.16}{Definition\nobreakspace 13.2.16\null }, \lk{definition.13.4.5}{Definition\nobreakspace 13.4.5\null }) by $\Phi_1|_S$ and $\Phi_1^{(b_\circ)}|_S$ makes $\Psi_{\mathrm{out}}^*E_{\mathrm{out}}$ a coordinate-flag row germ on $\Omega_+$, and hence on $U_{\mathrm{out}}$ (\lk{lemma.11.2.36}{Lemma\nobreakspace 11.2.36\null }, \lk{lemma.11.2.24}{Lemma\nobreakspace 11.2.24\null }).
\end{enumerate}

\emph{Step~3: $G$ is a flagged-stratified family.}
Put $\beta(T_1)=b'-\tfrac12(b'-a')T_1$ and $h=\tfrac12(b''+b)$.
The closed subpolyhedra
\[
  \{\psi(r,T_1)\leq \beta(T_1)\},\qquad
  \{\beta(T_1)\leq\psi(r,T_1)\leq h\},\qquad
  \{\psi(r,T_1)\geq h\}
\]
cover $\R^n\times\DSt{k}\times P$.
They lie in $U_{\mathrm{in}}$, $\Omega_{\mathrm{mid}}$, and $U_{\mathrm{out}}$, respectively, because $\psi(r,0)<b'=\beta(0)$ and $a'<\beta(T_1)<b'$ for $T_1>0$.
By Steps~1 and~2 and \lk{lemma.13.3.6}{Lemma\nobreakspace 13.3.6\null }, the three pieces glue to a unique $G\in\PLStrat$.
Since $G$ restricts on every member of $\{U_{\mathrm{in}},\Omega_{\mathrm{mid}},U_{\mathrm{out}}\}$ to a coordinate-flag row germ, $G$ is a flagged-stratified family over $\DSt{k}\times P$ (\lk{section*.1466}{Lemma\nobreakspace 13.4.45\null \nobreakspace\textup{{\textup  {(i)}}\null }}, \lk{lemma.13.11.15}{Lemma\nobreakspace 13.11.15\null }).

\emph{Step~4: $G$ has flag-compact fibres.}
At $T_1=0$, $G_{(t,p)}=(E_{\mathrm{in}})_{(t,p)}\in\Past(\FlagR{n})$.
At $T_1>0$, $G_{(t,p)}$ agrees outside the compact cube $D_{\psi(-,T_1)^{-1}(b)}$ with the flag-compact fibre $\psi^n(-,T_1)^*(E_{\mathrm{out}})_{\mu_\sharp(t,p)}$ (\lk{lemma.18.1.15}{Lemma\nobreakspace 18.1.15\null }).
Since $G_{(t,p)}$ is flagged-stratified (\lk{section*.1550}{Theorem\nobreakspace 13.9.1\null \nobreakspace\textup{{\textup  {(i)}}\null }}), it is flag-compact by \lk{lemma.19.1.11}{Lemma\nobreakspace 19.1.11\null }.

\emph{Step~5: stratumwise skeleton properness, proving~\lk{section*.2341}{\textup{{\textup  {(i)}}\null }}.}
Fix $S=\Row_j^k\times P$ ($0\leq j\leq k$), $0\leq d'\leq n-1$, and compact $K\subseteq\R^{d'}\times S$ with $K_S=\pr_S(K)$.
\begin{enumerate}[label=\textup{(\arabic*)}]
  \item If $j=0$, then $T_1=0$ and $G_S^{\leq d'}=(E_{\mathrm{in}})_S^{\leq d'}$, on which $(\last_{d'},\pr_S)$ is proper (\lk{section*.1507}{Definition\nobreakspace 13.6.4\null \nobreakspace\textup{{\textup  {(2)}}\null }}).
  \item If $j\geq1$, then $T_1\geq u_{\min}>0$ on $K_S$.
  Let $S'$ be the row containing $\mu_\sharp(S)$ (Step~2), and let $\psi^0$ be the identity of $\R^0$.
  The set
  \[
    K'=\bigl\{\bigl(\psi^{d'}(v,T_1),\mu_\sharp(t,p)\bigr):(v,t,p)\in K\bigr\}\subseteq\R^{d'}\times S'
  \]
  is compact, so $L=(E_{\mathrm{out}})_{S'}^{\leq d'}\cap(\last_{d'},\pr_{S'})^{-1}(K')$ is compact (\lk{section*.1507}{Definition\nobreakspace 13.6.4\null \nobreakspace\textup{{\textup  {(2)}}\null }}).
  Let $(x,t,p)\in G_S^{\leq d'}$ with $(\last_{d'}x,t,p)\in K$.
  If $\psi(r,T_1)\leq b''$, then $\psi^n(x,T_1)\in D_{b''}$ (\lk{lemma.19.1.7}{Lemma\nobreakspace 19.1.7\null }).
  If $\psi(r,T_1)>b''$, then $\Psi_{\mathrm{out}}(x,t,p)\in L$, because $\Psi_{\mathrm{out}}$ preserves relative spatial dimensions (Step~2).
  In both cases $\psi^n(x,T_1)$ lies in the compact set $D_{b''}\cup\pr_{\R^n}(L)$.
  Since $(x,t,p)\mapsto(\psi^n(x,T_1),t,p)$ is a homeomorphism over $\{T_1>0\}\times P$ (\lk{lemma.19.1.6}{Lemma\nobreakspace 19.1.6\null }), $G_S^{\leq d'}\cap(\last_{d'},\pr_S)^{-1}(K)$ lies in a compact subset of $\R^n\times K_S$.
  It is closed (\lk{lemma.13.4.46}{Lemma\nobreakspace 13.4.46\null }), hence compact.
\end{enumerate}
By Steps~3--5 and \lk{theorem.18.2.5}{Theorem\nobreakspace 18.2.5\null }, $G\in\Past^+(\FlagR{n}\times\DSt{k}\times P)$.

\emph{Step~6: clauses~\lk{section*.2342}{\textup{{\textup  {(ii)}}\null }}--\lk{section*.2343}{\textup{{\textup  {(iii)}}\null }}.}
Both $D_{a'}\times\DSt{k}\times P$ and $\R^n\times\{e_0\}\times P$ lie in $U_{\mathrm{in}}$, where $G=E_{\mathrm{in}}$.
On $\Delta^{[1,k]}\times P$ we have $T_1=1$, so $\psi(-,1)=\id$ (\lk{section*.2293}{Lemma\nobreakspace 19.1.5\null \nobreakspace\textup{{\textup  {(i)}}\null }}) and $\tau=\mu=1$.
There $G$ restricts to $E_{\mathrm{in}}=E_{\mathrm{out}}$ on $\{r<b\}$ and to $E_{\mathrm{out}}$ on $\{r>b''\}$, so $G=E_{\mathrm{out}}$ (\lk{lemma.13.3.6}{Lemma\nobreakspace 13.3.6\null }).
This proves~\lk{section*.2342}{\textup{{\textup  {(ii)}}\null }}.
Since $a'=d+1+\tfrac14\eta_0$ and $A$ has collar width $\eta_0$, the equality $G=E_{\mathrm{in}}$ on $D_{a'}\times\DSt{k}\times P$ and \lk{section*.2072}{Lemma\nobreakspace 17.1.14\null \nobreakspace\textup{{\textup  {(ii)}}\null }} show that $D_{d+1}$ is collared in $G$ with width $\tfrac14\eta_0$ (\lk{section*.2058}{Lemma\nobreakspace 17.1.7\null \nobreakspace\textup{{\textup  {(ii)}}\null }}), proving~\lk{section*.2343}{\textup{{\textup  {(iii)}}\null }}.
\end{proof}

\begin{definition}[Staircase simplices of uniform collar width]
\label{def:emod-uniform-staircase-simplices}
Let $n\geq1$, $d,k,q\geq0$, and $\eta_0\in(0,1/4)$.
Let $(\mathrm{St}_{k,\eta_0}^{\mathrm{fix},d})_q$ be the set of tuples $\mathbf A=(A^{(0)},\ldots,A^{(k)})\in(\mathrm{St}_k^{\mathrm{fix},d})_q$ (\lk{definition.19.2.6}{Definition\nobreakspace 19.2.6\null }) such that, for every $0\leq m\leq k$:
\begin{enumerate}[label=\textup{(\arabic*)}]
  \item\ilb{item:emod-uniform-staircase-simplices-collars-inner-cubes}
    the inner cubes $D_{d+1},\ldots,D_{d+m}$ have two-sided normal collar width $\eta_0$ in $A^{(m)}$ (\lk{definition.17.1.6}{Definition\nobreakspace 17.1.6\null });
  \item\ilb{item:emod-uniform-staircase-simplices-outer-collar-width-bound}
    $\eta_0$ is a collar width of $A^{(m)}$ (\lk{definition.17.1.5}{Definition\nobreakspace 17.1.5\null });
  \item\ilb{item:emod-uniform-staircase-simplices-compatibility-successive-faces}
    $d_0A^{(m)}=A^{(m+1)}\|_{D_{d+m+1}}$ when $m<k$.
\end{enumerate}
For $d=0$ we write $\mathrm{St}_{k,\eta_0}^{\mathrm{fix}}=\mathrm{St}_{k,\eta_0}^{\mathrm{fix},0}$, regarded as a subset of $\mathrm{St}_k^{\mathrm{fix}}$ (\lk{construction.17.3.25}{Construction\nobreakspace 17.3.25\null }).
\end{definition}

\begin{construction}[The core-chain section]
\label{con:emod-core-chain-section}
Let $n\geq1$, $d,k,q\geq0$, $\eta_0\in(0,1/4)$, and $\mathbf A=(A^{(0)},\ldots,A^{(k)})\in(\mathrm{St}_{k,\eta_0}^{\mathrm{fix},d})_q$ (\lk{definition.19.3.4}{Definition\nobreakspace 19.3.4\null }).
Define $\operatorname{Sec}_{k,\eta_0}(\mathbf A)$, simultaneously for all $d\geq0$, by recursion on $k$:
\begin{enumerate}[label=\textup{(\arabic*)}]
  \item\ilb{item:emod-core-chain-section-degree-zero}
    For $k=0$, put $\operatorname{Sec}_{0,\eta_0}(A^{(0)})=\operatorname{ext}(A^{(0)})$ (\lk{construction.17.1.12}{Construction\nobreakspace 17.1.12\null }).
  \item\ilb{item:emod-core-chain-section-inductive}
    For $k\geq1$, let $E_{\mathrm{suf}}=\operatorname{Sec}_{k-1,\eta_0}(A^{(1)},\ldots,A^{(k)})$, formed at $d+1$, and put
    \[
      \operatorname{Sec}_{k,\eta_0}(\mathbf A)=\operatorname{Glue}\bigl(A^{(0)},\,E_{\mathrm{suf}},\,1\bigr)
    \]
    in case~\lk{section*.2339}{Construction\nobreakspace 19.3.2\null \nobreakspace\textup{{\textup  {(1)}}\null }}.
\end{enumerate}
\end{construction}

The next lemma shows that the recursion of \lk{construction.19.3.5}{Construction\nobreakspace 19.3.5\null } is well defined and produces a semi-simplicial section of $\pi_{\mathrm{Stair},k}^{\mathrm{fix}}$ over $\mathrm{St}_{k,\eta_0}^{\mathrm{fix},d}$ with suffix collars.

\begin{lemma}[The core-chain section is a semi-simplicial section over $\mathrm{St}_{k,\eta_0}^{\mathrm{fix},d}$]
\label{lem:emod-core-chain-section}
Let $n\geq1$, $d,k\geq0$, and $\eta_0\in(0,1/4)$; we use \lk{definition.19.2.6}{Definition\nobreakspace 19.2.6\null }, \lk{construction.19.2.7}{Construction\nobreakspace 19.2.7\null }, \lk{definition.19.3.4}{Definition\nobreakspace 19.3.4\null }, and \lk{construction.19.3.5}{Construction\nobreakspace 19.3.5\null }.
Then the recursion of \lk{construction.19.3.5}{Construction\nobreakspace 19.3.5\null } is well defined and yields a map of semi-simplicial sets
\[
  \operatorname{Sec}_{k,\eta_0}\colon\mathrm{St}_{k,\eta_0}^{\mathrm{fix},d}\longrightarrow\CoreCh_k^{\mathrm{fix},d}
\]
whose composite $\pi_{\mathrm{Stair},k}^{\mathrm{fix}}\circ\operatorname{Sec}_{k,\eta_0}$ is the inclusion $\mathrm{St}_{k,\eta_0}^{\mathrm{fix},d}\subseteq\mathrm{St}_k^{\mathrm{fix},d}$.
Moreover, for every $\mathbf A\in(\mathrm{St}_{k,\eta_0}^{\mathrm{fix},d})_q$ and every $0\leq m\leq k$, the cube $D_{d+m+1}$ is collared in $\operatorname{Sec}_{k,\eta_0}(\mathbf A)$ over $\Delta^{[m,k]}\times\Delta^q$ (\lk{definition.17.1.6}{Definition\nobreakspace 17.1.6\null }), with two-sided normal collar width $\tfrac14\eta_0$ for $m<k$ and $\eta_0$ for $m=k$.
\end{lemma}
\begin{proof}[prf:emod-core-chain-section]
We prove the lemma by induction on $k\geq0$ simultaneously for all $d\geq0$, using \lk{notation.19.3.1}{Notation\nobreakspace 19.3.1\null } with $j=d+1$.
At $k=0$, we have $\operatorname{Sec}_{0,\eta_0}(A^{(0)})=\operatorname{ext}(A^{(0)})\in\Past(\FlagR{n}\times\Delta^q)\subseteq\Past^+(\FlagR{n}\times\Delta^q)$ (\lk{section*.2072}{Lemma\nobreakspace 17.1.14\null \nobreakspace\textup{{\textup  {(ii)}}\null }}, \lk{theorem.18.1.1}{Theorem\nobreakspace 18.1.1\null }), in which $D_{d+1}$ has two-sided normal collar width $\eta_0$ over $\Delta^{[0,0]}\times\Delta^q$ and~\textup{(S-Box)}, \textup{(S-Col)}, and~\textup{(S-Esc)} hold with $\pi_{\mathrm{Stair},0}^{\mathrm{fix}}(\operatorname{ext}(A^{(0)}))=A^{(0)}$.

Assume $k\geq1$ and the claim holds at $k-1$ for all $d\geq0$.
Let $\mathbf A=(A^{(0)},\ldots,A^{(k)})\in(\mathrm{St}_{k,\eta_0}^{\mathrm{fix},d})_q$.
By the induction hypothesis at $d+1$, $E_{\mathrm{suf}}=\operatorname{Sec}_{k-1,\eta_0}(A^{(1)},\ldots,A^{(k)})$ belongs to $(\CoreCh_{k-1}^{\mathrm{fix},d+1})_q$, restricts on $D_{d+m+1}\times\Delta^{[m,k]}\times\Delta^q$ to $A^{(m)}$ for every $1\leq m\leq k$, and has $D_{d+m+1}$ collared over $\Delta^{[m,k]}\times\Delta^q$ with width $\tfrac14\eta_0$ for $1\leq m<k$ and width $\eta_0$ for $m=k$.
Because $E_{\mathrm{suf}}\|_{D_{d+2}}=A^{(1)}$ has $D_{d+1}$ collared with width $\eta_0>b_{d+1}-(d+1)$ and satisfies $A^{(1)}\|_{D_{d+1}}=d_0A^{(0)}$ (\lk{definition.19.3.4}{Definition\nobreakspace 19.3.4\null }), $E_{\mathrm{suf}}$ agrees with $\operatorname{ext}(A^{(0)})|_{\Delta^{[1,k]}\times\Delta^q}$ on $D_{b_{d+1}}\times\Delta^{[1,k]}\times\Delta^q$.
Thus $E_{\mathrm{suf}}$ satisfies the hypothesis of case~\lk{section*.2339}{Construction\nobreakspace 19.3.2\null \nobreakspace\textup{{\textup  {(1)}}\null }}.
By \lk{lemma.19.3.3}{Lemma\nobreakspace 19.3.3\null }, $W=\operatorname{Sec}_{k,\eta_0}(\mathbf A)$ belongs to $\Past^+(\FlagR{n}\times\DSt{k}\times\Delta^q)$ and satisfies:
\begin{enumerate}[label=\textup{(\arabic*)}]
  \item $W=\operatorname{ext}(A^{(0)})$ on $D_{a_{d+1}'}\times\DSt{k}\times\Delta^q$ and on $\R^n\times\{e_0\}\times\Delta^q$, with $D_{d+1}$ collared in $W$ over $\DSt{k}\times\Delta^q$ of width $\tfrac14\eta_0$, verifying~\textup{(S-Box)}, \textup{(S-Col)}, and~\textup{(S-Esc)} at $m=0$;
  \item $W|_{\R^n\times\Delta^{[1,k]}\times\Delta^q}=E_{\mathrm{suf}}$, verifying~\textup{(S-Box)}, \textup{(S-Col)} with the stated suffix widths, and~\textup{(S-Esc)} for every $1\leq m\leq k$.
\end{enumerate}
Hence $W\in(\CoreCh_k^{\mathrm{fix},d})_q$ with $\pi_{\mathrm{Stair},k}^{\mathrm{fix}}(W)=\mathbf A$.
Here $\mu\equiv1$, so the regions and maps of \lk{construction.19.3.2}{Construction\nobreakspace 19.3.2\null } do not depend on the point of $\Delta^q$.
Outward continuation commutes with restriction along every face inclusion $\Delta^{q'}\to\Delta^q$ (\lk{lemma.17.1.40}{Lemma\nobreakspace 17.1.40\null }), and so does $E_{\mathrm{suf}}$ by the induction hypothesis.
By the uniqueness in \lk{lemma.19.3.3}{Lemma\nobreakspace 19.3.3\null }, $\operatorname{Sec}_{k,\eta_0}$ commutes with this restriction.
This completes the induction.
\end{proof}

\begin{lemma}[Fixed-cube core chains deform to the section over their staircase simplex]
\label{lem:emod-core-chain-deformation}
Let $n\geq1$, $d,k,q\geq0$, and $\eta_0\in(0,1/4)$, and let $E\in(\CoreCh_k^{\mathrm{fix},d})_q$ (\lk{definition.19.2.6}{Definition\nobreakspace 19.2.6\null }) with $\mathbf A=\pi_{\mathrm{Stair},k}^{\mathrm{fix}}(E)\in(\mathrm{St}_{k,\eta_0}^{\mathrm{fix},d})_q$ (\lk{definition.19.3.4}{Definition\nobreakspace 19.3.4\null }, \lk{construction.19.2.7}{Construction\nobreakspace 19.2.7\null }).
Suppose that for every $0\leq m\leq k$, the cube $D_{d+m+1}$ is collared in $E$ over $\Delta^{[m,k]}\times\Delta^q$ with two-sided normal collar width $\eta_0$ (\lk{definition.17.1.6}{Definition\nobreakspace 17.1.6\null }).
Then:
\begin{enumerate}[label=\textup{(\roman*)}]
  \item\ilb{item:emod-core-chain-deformation-homotopies}
    $E$ is joined to $\operatorname{Sec}_{k,\eta_0}(\mathbf A)$ (\lk{construction.19.3.5}{Construction\nobreakspace 19.3.5\null }, \lk{lemma.19.3.6}{Lemma\nobreakspace 19.3.6\null }) by a chain of $2k$ homotopies $H\in\Past^+(\FlagR{n}\times\DSt{k}\times(\Delta^q\times[0,1]_s))$, commuting with restriction along every face inclusion $\Delta^{q'}\to\Delta^q$.
    For every such $H$ and every $0\leq m\leq k$, the cube $D_{d+m+1}$ is collared in $H$ over $\Delta^{[m,k]}\times(\Delta^q\times[0,1]_s)$ with two-sided normal collar width $\tfrac14\eta_0$, and $H\|_{D_{d+m+1}\times\Delta^{[m,k]}\times(\Delta^q\times[0,1]_s)}=A^{(m)}\times[0,1]_s$.
    Moreover, for every $(v,s)\in\Delta^q\times[0,1]_s$ and every $x\in\R^n$, the points $x$ and $\clamp_{D_{d+m+1}}(x)$ lie in one member of the fibre of $H$ at $(e_m,v,s)$.
  \item\ilb{item:emod-core-chain-deformation-simplicial}
    For every homotopy $H$ in this chain and every affine map $g\colon\Delta^{q'}\to\Delta^q\times[0,1]_s$, the pullback $(\id\times g)^*H$ belongs to $(\CoreCh_k^{\mathrm{fix},d})_{q'}$ with $\pi_{\mathrm{Stair},k}^{\mathrm{fix}}((\id\times g)^*H)=(\pr_{\Delta^q}\circ g)^*\mathbf A$.
    In particular, triangulating each $\Delta^q\times[0,1]_s$ by the shuffle triangulation of $\Delta^q\times\Delta^1$ yields $2k$ simplicial homotopies in $\CoreCh_k^{\mathrm{fix},d}$ over $\mathbf A$, compatible with faces.
\end{enumerate}
\end{lemma}
\begin{proof}[prf:emod-core-chain-deformation]
We prove~\lk{section*.2351}{\textup{{\textup  {(i)}}\null }} by induction on $k\geq0$ simultaneously for all $d\geq0$, using \lk{notation.19.3.1}{Notation\nobreakspace 19.3.1\null } with $j=d+1$, and then deduce~\lk{section*.2352}{\textup{{\textup  {(ii)}}\null }}.
By the \emph{clamp condition} at $(e_m,v,s)$ we mean the last condition of~\lk{section*.2351}{\textup{{\textup  {(i)}}\null }}.
At $k=0$, condition~\textup{(S-Esc)} forces $E=\operatorname{ext}(A^{(0)})=\operatorname{Sec}_{0,\eta_0}(A^{(0)})$, requiring $0$ homotopies.

Assume $k\geq1$ and~\lk{section*.2351}{\textup{{\textup  {(i)}}\null }} holds at $k-1$ for all $d\geq0$.
We deform $E$ to $\operatorname{Sec}_{k,\eta_0}(\mathbf A)$ in three steps.

\emph{Step~1: dyadic exhaustion onto $D_{d+1}$.}
At $e_0$, condition~\textup{(S-Esc)} gives $E|_{\R^n\times\{e_0\}\times\Delta^q}=\operatorname{ext}(A^{(0)}|_{e_0})$, which has end radius $R=d+1-\eta_0<d+1-\tfrac12\eta_0$ (\lk{section*.2072}{Lemma\nobreakspace 17.1.14\null \nobreakspace\textup{{\textup  {(ii)}}\null }}).
By \lk{section*.1514}{Lemma\nobreakspace 13.6.10\null \nobreakspace\textup{{\textup  {(i)}}\null }}, for every $1\leq i\leq n$, every point of $(E|_{\{e_0\}\times\Delta^q})^{\leq n-i}$ has $\abs{x_i}\leq R<d+1-\tfrac12\eta_0$, so $D_{d+1}$ avoids $E$ with margin $\tfrac12\eta_0$ over $\BZoom^{\mathrm{row}}_0=\{e_0\}\times\Delta^q$ (\lk{definition.19.1.9}{Definition\nobreakspace 19.1.9\null }).
Apply \lk{lemma.19.1.10}{Lemma\nobreakspace 19.1.10\null } at $m=0$ to $E$ with $B=D_{d+1}$, $a_i=a_{d+1}'$, $b_i=b_{d+1}'$, and $w_0(t,s)=\min\{1,T_1(t)+(1-s)\}$.
This yields a homotopy $\mathcal E^{\mathrm I}\in\Past^+(\FlagR{n}\times\DSt{k}\times(\Delta^q\times[0,1]_s))$, commuting with face restrictions, from $E$ to $E^{(1)}=\mathcal E^{\mathrm I}|_{s=1}$.
By \lk{section*.2304}{Lemma\nobreakspace 19.1.10\null \nobreakspace\textup{{\textup  {(ii)}}\null }}, $\mathcal E^{\mathrm I}$ agrees with $E\times[0,1]_s$ on $D_{a_{d+1}'}\times\DSt{k}\times(\Delta^q\times[0,1]_s)$ and on $\Delta^{[1,k]}\times(\Delta^q\times[0,1]_s)$.
Hence, for every $0\leq m\leq k$, $D_{d+m+1}$ is collared in $\mathcal E^{\mathrm I}$ over $\Delta^{[m,k]}\times(\Delta^q\times[0,1]_s)$ with width $\tfrac14\eta_0$ and constant restriction $A^{(m)}\times[0,1]_s$.
For $m\geq1$, the clamp condition at $(e_m,v,s)$ holds by agreement on $\Delta^{[1,k]}$ and \lk{lemma.19.2.9}{Lemma\nobreakspace 19.2.9\null }.
At $(e_0,v,s)$, the fibre of $\mathcal E^{\mathrm I}$ is the pullback of the fibre of $\operatorname{ext}(A^{(0)})$ along $h=\psi_{d+1}^n(-,1-s)$, which fixes $D_{d+1}$ and satisfies $\clamp_{D_{d+1}}\circ h=\clamp_{D_{d+1}}$ (\lk{lemma.19.1.7}{Lemma\nobreakspace 19.1.7\null }).
Thus $h$ maps the segment from $x$ to $\clamp_{D_{d+1}}(x)$ onto a connected set with a single clamp, which lies in one member of $\operatorname{ext}(A^{(0)})$ by \lk{section*.2103}{Lemma\nobreakspace 17.1.39\null \nobreakspace\textup{{\textup  {(i)}}\null }}.
This is the clamp condition at $(e_0,v,s)$.

\emph{Step~2: time reparametrization onto $\Delta^{[1,k]}$.}
Since $D_{d+1}$ has two-sided collar width $\eta_0$ in $E$, \lk{section*.2065}{Lemma\nobreakspace 17.1.10\null \nobreakspace\textup{{\textup  {(ii)}}\null }} shows that $E\times[0,1]_s$ agrees with $\operatorname{ext}(A^{(0)})\times[0,1]_s$ on $D_{b_{d+1}}\times\DSt{k}\times(\Delta^q\times[0,1]_s)$, since $b_{d+1}=d+1+\tfrac58\eta_0<d+1+\eta_0$.
Apply \lk{lemma.19.3.3}{Lemma\nobreakspace 19.3.3\null } in case~\lk{section*.2340}{Construction\nobreakspace 19.3.2\null \nobreakspace\textup{{\textup  {(2)}}\null }} on $P=\Delta^q\times[0,1]_s$ to $A^{(0)}\times[0,1]_s$, $E_{\mathrm{out}}=E\times[0,1]_s$, and $\mu(u,v,s)=\min\{1,u+s\}$ for $v\in\Delta^q$.
This yields $\mathcal E^{\mathrm{II}}\in\Past^+(\FlagR{n}\times\DSt{k}\times(\Delta^q\times[0,1]_s))$, commuting with face restrictions, with $\mathcal E^{\mathrm{II}}|_{s=0}=E^{(1)}$ and $\mathcal E^{\mathrm{II}}|_{s=1}=E^{(2)}=\operatorname{Glue}(A^{(0)},E|_{\Delta^{[1,k]}},1)$.
At $s=0$ we have $\tau=T_1$, and $E^{(1)}$ is the pullback of $E$ along $x\mapsto y=\psi_{d+1}^n(x,T_1)$.
Where $\norm{y}_\infty<b_{d+1}$, the family $E$ is $\operatorname{ext}(A^{(0)})$ near $y$, and $x$ and $y$ have the same clamp to $D_{d+1}$, so they lie in one member of $\operatorname{ext}(A^{(0)})$ over each base point and $E^{(1)}=\operatorname{ext}(A^{(0)})$ there.
Where $\norm{y}_\infty>b_{d+1}''$, both families are the pullback of $E$ along $x\mapsto y$.
At $s=1$ the map $\Psi_{\mathrm{out}}$ factors through $\R^n\times\Delta^{[1,k]}\times(\Delta^q\times[0,1]_s)$, and component pullbacks compose (\lk{section*.1381}{Lemma\nobreakspace 13.3.3\null \nobreakspace\textup{{\textup  {(i)}}\null }}).
By \lk{lemma.19.3.3}{Lemma\nobreakspace 19.3.3\null }\lk{section*.2342}{\textup{{\textup  {(ii)}}\null }}--\lk{section*.2343}{\textup{{\textup  {(iii)}}\null }}, $\mathcal E^{\mathrm{II}}$ equals $\operatorname{ext}(A^{(0)})\times[0,1]_s$ on $D_{a_{d+1}'}\times\DSt{k}\times(\Delta^q\times[0,1]_s)$ and on $\R^n\times\{e_0\}\times(\Delta^q\times[0,1]_s)$, and equals $E\times[0,1]_s$ on $\Delta^{[1,k]}\times(\Delta^q\times[0,1]_s)$.
Hence $\mathcal E^{\mathrm{II}}$ has the collars, the constant restrictions, and the clamp conditions of~\lk{section*.2351}{\textup{{\textup  {(i)}}\null }}.

\emph{Step~3: inductive deformation of the suffix $\Delta^{[1,k]}$.}
By the induction hypothesis at $k-1$ and $d+1$, let $H^{(\ell)}\in\Past^+(\FlagR{n}\times\DSt{[1,k]}\times(\Delta^q\times[0,1]_s))$ ($\ell=3,\ldots,2k$) be the $2(k-1)$ homotopies deforming $E|_{\Delta^{[1,k]}}$ to $E_{\mathrm{suf}}=\operatorname{Sec}_{k-1,\eta_0}(A^{(1)},\ldots,A^{(k)})$ over $(A^{(1)},\ldots,A^{(k)})$.
Each $H^{(\ell)}$ has constant restriction $A^{(1)}\times[0,1]_s$ on $D_{d+2}\times\Delta^{[1,k]}\times(\Delta^q\times[0,1]_s)$, matching $\operatorname{ext}(A^{(0)})|_{\Delta^{[1,k]}}\times[0,1]_s$ on $D_{b_{d+1}}$.
Applying \lk{lemma.19.3.3}{Lemma\nobreakspace 19.3.3\null } in case~\lk{section*.2339}{Construction\nobreakspace 19.3.2\null \nobreakspace\textup{{\textup  {(1)}}\null }} to $(A^{(0)}\times[0,1]_s,H^{(\ell)})$ yields homotopies $\widetilde H^{(\ell)}\in\Past^+(\FlagR{n}\times\DSt{k}\times(\Delta^q\times[0,1]_s))$, commuting with face restrictions, joining $E^{(2)}$ to $\operatorname{Sec}_{k,\eta_0}(\mathbf A)$.
By \lk{lemma.19.3.3}{Lemma\nobreakspace 19.3.3\null }\lk{section*.2342}{\textup{{\textup  {(ii)}}\null }}--\lk{section*.2343}{\textup{{\textup  {(iii)}}\null }} and the induction hypothesis on $H^{(\ell)}$, each $\widetilde H^{(\ell)}$ has the collars, the constant restrictions, and the clamp conditions of~\lk{section*.2351}{\textup{{\textup  {(i)}}\null }}.
This completes the induction for~\lk{section*.2351}{\textup{{\textup  {(i)}}\null }}.

\emph{Assertion~\lk{section*.2352}{\textup{{\textup  {(ii)}}\null }}.}
Let $H$ be one of the $2k$ homotopies, let $g\colon\Delta^{q'}\to\Delta^q\times[0,1]_s$ be affine, and put $U=(\id\times g)^*H$, an escape family by \lk{section*.2280}{Theorem\nobreakspace 18.4.2\null \nobreakspace\textup{{\textup  {(ii)}}\null }}.
The fibre of $U$ at $(t,v)$ is the fibre of $H$ at $(t,g(v))$ (\lk{section*.1384}{Lemma\nobreakspace 13.3.3\null \nobreakspace\textup{{\textup  {(iv)}}\null }}).
Hence, for every $0\leq m\leq k$, $D_{d+m+1}$ is collared in $U$ over $\Delta^{[m,k]}\times\Delta^{q'}$ with width $\tfrac14\eta_0$ (\lk{lemma.17.1.11}{Lemma\nobreakspace 17.1.11\null }), and $x$ and $\clamp_{D_{d+m+1}}(x)$ lie in one member of the fibre of $U$ at $(e_m,v)$ for every $x\in\R^n$ and every $v\in\Delta^{q'}$.
By \lk{lemma.19.2.9}{Lemma\nobreakspace 19.2.9\null }, $U\in(\CoreCh_k^{\mathrm{fix},d})_{q'}$.
On every open face of $D_{d+m+1}$, $H$ is pulled back from $A^{(m)}$ along the projection off $s$, so $U\|_{D_{d+m+1}\times\Delta^{[m,k]}\times\Delta^{q'}}=(\pr_{\Delta^q}\circ g)^*A^{(m)}$ (\lk{section*.1381}{Lemma\nobreakspace 13.3.3\null \nobreakspace\textup{{\textup  {(i)}}\null }}).
Therefore $\pi_{\mathrm{Stair},k}^{\mathrm{fix}}(U)=(\pr_{\Delta^q}\circ g)^*\mathbf A$.

For a simplex $(\alpha,\beta)$ of $\Delta^q\times\Delta^1$, take $g=(\abs\alpha,\abs\beta)$.
These pullbacks commute with simplicial operators and with the restrictions of $H$ to external faces.
Hence the $2k$ homotopies give $2k$ simplicial homotopies in $\CoreCh_k^{\mathrm{fix},d}$ over $\mathbf A$, compatible with faces, whose nondegenerate simplices of top dimension are the shuffles.
\end{proof}

\begin{theorem}[Forgetting the escape family is an equivalence]
\label{thm:emod-left-bridge}
For every $n\geq0$ and every $k\geq0$, the map $\pi_{\mathrm{Stair},k}\colon\abs{\CoreCh_k}\to\Stair(\NestR{n})_k$ of \lk{construction.19.2.5}{Construction\nobreakspace 19.2.5\null } is an equivalence of spaces.
\end{theorem}
\begin{proof}[prf:emod-left-bridge]
For $n=0$, both spaces are terminal (\lk{convention.19.2.8}{Convention\nobreakspace 19.2.8\null }); assume $n\geq1$.
By \lk{lemma.19.2.10}{Lemma\nobreakspace 19.2.10\null }, $\pi_{\mathrm{Stair},k}$ is equivalent to the realization of $\pi_{\mathrm{Stair},k}^{\mathrm{fix}}\colon\CoreCh_k^{\mathrm{fix}}\to\mathrm{St}_k^{\mathrm{fix}}$ between Kan complexes.
By the Kan case of \lk{lemma.14.1.4}{Lemma\nobreakspace 14.1.4\null }, it suffices, for every $p\geq0$ and every commutative square
\[
  \dg{178}{107.50174pt}{28.03026pt}{28.64334pt}
\]
to deform $E_\partial$ over $\mathbf A|_{\partial\Delta^p}$ to a map admitting the dashed lift.
Choose $\eta_0\in(0,1/4)$ such that $\mathbf A\in(\mathrm{St}_{k,\eta_0}^{\mathrm{fix}})_p$ (\lk{definition.19.3.4}{Definition\nobreakspace 19.3.4\null }) and, for every $0\leq m\leq k$, $D_{m+1}$ is collared in $E_\partial$ over $\Delta^{[m,k]}\times\partial\Delta^p$ with two-sided normal collar width $\eta_0$.
By \lk{section*.2352}{Lemma\nobreakspace 19.3.7\null \nobreakspace\textup{{\textup  {(ii)}}\null }} with $d=0$, the $2k$ simplicial homotopies deform $E_\partial$ in $\CoreCh_k^{\mathrm{fix}}$ over $\mathbf A|_{\partial\Delta^p}$ to $\operatorname{Sec}_{k,\eta_0}(\mathbf A|_{\partial\Delta^p})$, compatibly with faces.
By \lk{lemma.19.3.6}{Lemma\nobreakspace 19.3.6\null }, $\operatorname{Sec}_{k,\eta_0}(\mathbf A)$ is a dashed lift for $\operatorname{Sec}_{k,\eta_0}(\mathbf A|_{\partial\Delta^p})$.
Hence $\pi_{\mathrm{Stair},k}$ is an equivalence for all $n,k\geq0$.
\end{proof}

\section{Forgetting the core chain}\label{sec:emod-forget-core}

We show that $\pi_{\mathrm{Esc}}$ is a levelwise equivalence by adding the boxes $B_0,\ldots,B_k$ of a core chain one at a time.
We add $B_m$ for $0\leq m<k$ by \lk{lemma.19.4.4}{Lemma\nobreakspace 19.4.4\null } and $B_k$ by \lk{lemma.19.1.15}{Lemma\nobreakspace 19.1.15\null }.
Each box is collared by \lk{lemma.19.1.14}{Lemma\nobreakspace 19.1.14\null } and exhausted by \lk{lemma.19.1.10}{Lemma\nobreakspace 19.1.10\null }.

\begin{construction}[Rescaled cubes]
\label{con:emod-stage-boxes}
Let $n\geq1$, $k\geq0$, $0\leq m\leq k$, $\eta_0\in(0,1/4)$, and $1=\lambda_0>\lambda_1>\cdots>\lambda_m>0$; we use \lk{notation.19.3.1}{Notation\nobreakspace 19.3.1\null }.
Set $\operatorname{Resc}_{m,0}=\id_{\R^n}$, and for every $1\leq r\leq k$, define recursively
\[
  \operatorname{Resc}_{m,r}=\psi_r^n\bigl(-,\lambda_{\min(r,m)}\bigr)\circ\operatorname{Resc}_{m,r-1}.
\]
For every $1\leq r\leq k+1$, put $\widetilde D_r^{(m)}=\operatorname{Resc}_{m,r-1}^{-1}(D_r)$, and write $\widetilde{\mathbf D}^{(m)}=(\widetilde D_1^{(m)}\boxin\cdots\boxin\widetilde D_{k+1}^{(m)})$.
\end{construction}

\begin{definition}[Homotopy of core-chain pairs]
\label{def:emod-homotopy-of-pairs}
Let $n\geq1$ and $k,p\geq0$, let $E_0,E_1\in\Past^+(\FlagR{n}\times\DSt{k}\times\Delta^p)$, and when $p\geq1$ let $(\widetilde{\mathbf D}_0,E_0|_{\partial\Delta^p}),(\widetilde{\mathbf D}_1,E_1|_{\partial\Delta^p})\in\CoreCh_k(\partial\Delta^p)$ (\lk{definition.19.2.1}{Definition\nobreakspace 19.2.1\null }).
A \emph{homotopy of pairs}
\[
  \bigl(E_0,\,(\widetilde{\mathbf D}_0,E_0|_{\partial\Delta^p})\bigr)
  \;\leadsto\;
  \bigl(E_1,\,(\widetilde{\mathbf D}_1,E_1|_{\partial\Delta^p})\bigr)
\]
consists of an escape family $H\in\Past^+(\FlagR{n}\times\DSt{k}\times(\Delta^p\times[0,1]_s))$ with $H|_{s=0}=E_0$ and $H|_{s=1}=E_1$ together with, when $p\geq1$, a moving box chain $\widetilde{\mathbf D}=(\widetilde D_{1,s}\boxin\cdots\boxin\widetilde D_{k+1,s})_{s\in[0,1]}$ with PL endpoint functions on $\partial\Delta^p\times[0,1]_s$ satisfying $\widetilde{\mathbf D}|_{s=0}=\widetilde{\mathbf D}_0$, $\widetilde{\mathbf D}|_{s=1}=\widetilde{\mathbf D}_1$, and the condition that for every affine map $g\colon\Delta^q\to\partial\Delta^p\times[0,1]_s$, the pullback $(g^*\widetilde{\mathbf D},(\id_{\R^n\times\DSt{k}}\times g)^*H)$ lies in $(\CoreCh_k)_q$.
When $p=0$, the boundary data are vacuous and a homotopy of pairs is a homotopy $H$ from $E_0$ to $E_1$.
\end{definition}

\begin{hypothesis}[The box-adding invariant]
\label{hyp:emod-bridge-invariant}
Let $n\geq1$, $k\geq0$, $0\leq m\leq k$, $p\geq0$, and $\eta_0\in(0,1/4)$, and when $p\geq1$ let $\mathbf A_\partial\in\mathrm{St}_{k,\eta_0}^{\mathrm{fix}}(\partial\Delta^p)$ (\lk{definition.19.3.4}{Definition\nobreakspace 19.3.4\null }).
Fix an escape family $E^{(m)}\in\Past^+(\FlagR{n}\times\DSt{k}\times\Delta^p)$, constant boxes $B_r=\prod_{i=1}^n[-M_{r,i},M_{r,i}]$ on $\Delta^p$ ($0\leq r<m$) with $B_0\boxin\cdots\boxin B_{m-1}$, collar widths $\eta_0^*,\ldots,\eta_{m-1}^*\in(0,1/4)$, and scale constants $1=\lambda_0>\lambda_1>\cdots>\lambda_m>0$ with $\operatorname{Resc}_{m,r}$ and $\widetilde{\mathbf D}^{(m)}$ as in \lk{construction.19.4.1}{Construction\nobreakspace 19.4.1\null } (taking the box and width lists empty and setting $B_{-1}^{+2}=D_1$ when $m=0$).
When $p\geq1$, define $\beta_m\colon\R^n\times\Delta^{[m,k]}\times\partial\Delta^p\to\R^n\times\DSt{k}\times\partial\Delta^p$ by
\[
  \beta_m\bigl(x,(1,\ldots,1,T_{m+1},\ldots,T_k),q\bigr)
  =\bigl(x,(\lambda_1,\ldots,\lambda_m,\lambda_m T_{m+1},\ldots,\lambda_m T_k),q\bigr).
\]
On each facet of $\partial\Delta^p$, $\beta_m$ is the product of $\id_{\R^n}$ with a row-preserving map (\lk{definition.13.3.1}{Definition\nobreakspace 13.3.1\null }), and we read formulas with $\beta_m$ facet by facet.
These data \emph{satisfy the box-adding invariant at $m$} if:
\begin{enumerate}[label=\textup{(\arabic*)}]
  \item\ilb{item:emod-bridge-invariant-inductive-interior-collar}
    over $\Delta^p$, for every $0\leq r<m$, $B_r$ is collared in $E^{(m)}$ over $\Delta^{[r,k]}\times\Delta^p$ with two-sided normal collar width $\eta_r^*>0$ (\lk{definition.17.1.6}{Definition\nobreakspace 17.1.6\null }) and satisfies~\textup{(S-Esc)} at $e_r$ (\lk{definition.19.2.1}{Definition\nobreakspace 19.2.1\null });
  \item\ilb{item:emod-bridge-invariant-inductive-boundary}
    when $p\geq1$, over $\partial\Delta^p$:
    \begin{enumerate}[label=\textup{(\alph*)}]
      \item\ilb{item:emod-bridge-invariant-boundary-strict-chain-condition}
        $(\widetilde{\mathbf D}^{(m)},E^{(m)}|_{\partial\Delta^p})\in\CoreCh_k(\partial\Delta^p)$;
      \item\ilb{item:emod-bridge-invariant-nested-boxes-boundary}
        $\widetilde D_1^{(m)}\boxin B_0\boxin B_0^{+2}\boxin\widetilde D_2^{(m)}\boxin\cdots\boxin B_{m-1}^{+2}\boxin\widetilde D_{m+1}^{(m)}\boxin\cdots\boxin\widetilde D_{k+1}^{(m)}$ (\lk{notation.17.1.2}{Notation\nobreakspace 17.1.2\null });
      \item\ilb{item:emod-bridge-invariant-continuation-boundary-regions}
        for every $0\leq r<m$, every $x\in B_r^{+2}\setminus\operatorname{int}(\widetilde D_{r+1}^{(m)})$, and every $u\in\Delta^{[r,k]}\times\partial\Delta^p$, the points $(x,u)$ and $(\clamp_{\widetilde D_{r+1}^{(m)}}(x),u)$ lie in one member of $E^{(m)}$;
      \item\ilb{item:emod-bridge-invariant-prescribed-boundary-section-formula}
        $E^{(m)}|_{\R^n\times\Delta^{[m,k]}\times\partial\Delta^p}=\beta_m^*\operatorname{Sec}_{k,\eta_0}(\mathbf A_\partial)$ (\lk{construction.19.3.5}{Construction\nobreakspace 19.3.5\null }).
    \end{enumerate}
\end{enumerate}
\end{hypothesis}

\begin{lemma}[One box can be added to the box-adding invariant]
\label{lem:emod-right-bridge-stage}
Let $n\geq1$, $k\geq1$, $0\leq m<k$, $p\geq0$, and $\eta_0\in(0,1/4)$, and suppose the data $(E^{(m)},B_0,\ldots,B_{m-1},\eta_0^*,\ldots,\eta_{m-1}^*,\lambda_1,\ldots,\lambda_m)$ satisfy \lk{hypothesis.19.4.3}{Hypothesis\nobreakspace 19.4.3\null } at $m$.
Then there exist $B_m=\prod_{i=1}^n[-M_{m,i},M_{m,i}]$ with $B_{m-1}^{+2}\boxin(\widetilde D_{m+1}^{(m)})^{+2}\boxin B_m$ (omitting the middle box for $p=0$), $\eta_m^*\in(0,1/4)$, $\lambda_{m+1}\in(0,\lambda_m)$, and $E^{(m+1)}$, together with three composable homotopies of pairs (\lk{definition.19.4.2}{Definition\nobreakspace 19.4.2\null })
\begin{equations*}[rL]
  \bigl(E^{(m)},\,(\widetilde{\mathbf D}^{(m)},E^{(m)}|_{\partial\Delta^p})\bigr)
  &\;\leadsto\;\bigl(E^{(m,1)},\,(\widetilde{\mathbf D}^{(m+1)},E^{(m,1)}|_{\partial\Delta^p})\bigr)\\
  &\;\leadsto\;\bigl(E^{(m,2)},\,(\widetilde{\mathbf D}^{(m+1)},E^{(m,2)}|_{\partial\Delta^p})\bigr)\\
  &\;\leadsto\;\bigl(E^{(m+1)},\,(\widetilde{\mathbf D}^{(m+1)},E^{(m+1)}|_{\partial\Delta^p})\bigr),
\end{equations*}
such that $(E^{(m+1)},B_0,\ldots,B_m,\eta_0^*,\ldots,\eta_m^*,\lambda_1,\ldots,\lambda_{m+1})$ satisfy \lk{hypothesis.19.4.3}{Hypothesis\nobreakspace 19.4.3\null } at $m+1$.
\end{lemma}
\begin{proof}[prf:emod-right-bridge-stage]
Write $P=\Delta^p$.
We use \lk{notation.19.1.1}{Notation\nobreakspace 19.1.1\null }, \lk{notation.19.3.1}{Notation\nobreakspace 19.3.1\null }, and \lk{construction.19.4.1}{Construction\nobreakspace 19.4.1\null }.
For $p=0$, omit every statement about $\partial P$.

\emph{Step~1: the conditions on fibres.}
For a partition $W$ of a subset of $\R^n\times X$ and a point $u\in X$, write $x\sim_u y$ in $W$ if $x$ and $y$ lie in one member of the fibre of $W$ at $u$.
All points of the segment from $x$ to $\clamp_D(x)$ have the same clamp to a box $D$.
Hence if, over $u$, each of these points lies in one member of $W$ with its clamp, then the whole segment lies in that member, and $x\sim_u\clamp_D(x)$.
The region $B_r^{+2}\setminus\operatorname{int}(\widetilde D_{r+1}^{(m)})$ contains with every point $x$ the segment from $x$ to $\clamp_{\widetilde D_{r+1}^{(m)}}(x)$.
Condition~\lk{section*.2359}{\textup{{\textup  {(2)}}\null }\nobreakspace \textup{{\textup  {(c)}}\null }} therefore says that $x\sim_u\clamp_{\widetilde D_{r+1}^{(m)}}(x)$ in $E^{(m)}$ for every $x\in B_r^{+2}\setminus\operatorname{int}(\widetilde D_{r+1}^{(m)})$ and every $u\in\Delta^{[r,k]}\times\partial P$.
By \lk{lemma.19.2.9}{Lemma\nobreakspace 19.2.9\null } with $k=0$, applied to the restriction to $\{e_r\}\times P$, condition~\textup{(S-Esc)} for a collared box $B_r$ says that $x\sim_{(e_r,q)}\clamp_{B_r}(x)$ for every $x\in\R^n$ and every $q\in P$.

The same argument transports clamps.
Let $h\colon\R^n\to\R^n$ be continuous, and let $D,D'$ be boxes with $\clamp_{D'}\circ h=h\circ\clamp_D$.
If every $z\in h([x,\clamp_D(x)])$ satisfies $z\sim_u\clamp_{D'}(z)$ in $W$, then $x$ and $\clamp_D(x)$ lie in one member of the pullback along $h$ of the fibre of $W$ at $u$, because these points $z$ form a connected set with the single clamp $h(\clamp_D(x))$.

Let $H\in\Past^+(\FlagR{n}\times\DSt{k}\times(P\times[0,1]_s))$, and let $\widetilde D_{1,s}\boxin\cdots\boxin\widetilde D_{k+1,s}$ be a moving box chain with PL endpoints on $\partial P\times[0,1]_s$.
Suppose that, for every $0\leq j\leq k$, the boxes $\widetilde D_{j+1,s}$ are collared with a common width in the fibres of $H$ over $\Delta^{[j,k]}\times\partial P\times[0,1]_s$, and $x\sim_{(e_j,q,s)}\clamp_{\widetilde D_{j+1,s}(q)}(x)$ in $H$ for every $x\in\R^n$ and every $(q,s)\in\partial P\times[0,1]_s$.
Then $H$ and this chain satisfy the condition of \lk{definition.19.4.2}{Definition\nobreakspace 19.4.2\null }.
Indeed, for an affine map $g\colon\Delta^{q'}\to\partial P\times[0,1]_s$, the pullback of $H$ is an escape family (\lk{section*.2280}{Theorem\nobreakspace 18.4.2\null \nobreakspace\textup{{\textup  {(ii)}}\null }}) whose fibre at $(t,v)$ is the fibre of $H$ at $(t,g(v))$ (\lk{section*.1384}{Lemma\nobreakspace 13.3.3\null \nobreakspace\textup{{\textup  {(iv)}}\null }}), so both conditions pass to it and \lk{lemma.19.2.9}{Lemma\nobreakspace 19.2.9\null } applies.
By the same lemma, $E^{(m)}$ and $\widetilde{\mathbf D}^{(m)}$ satisfy both conditions on every facet of $\partial P$.

\emph{Step~2: the box $B_m$ and the scale $\lambda_{m+1}$.}
Let
\[
  K=\{T_m\geq\tfrac12,\ T_{m+1}=0\}\times P,
\]
a compact convex polytope in row $m$, equal to $\{e_0\}\times P$ for $m=0$.
Choose $M_{m,n},\ldots,M_{m,1}$ in this order such that $B_m=\prod_{i=1}^n[-M_{m,i},M_{m,i}]$ satisfies $B_{m-1}^{+2}\boxin(\widetilde D_{m+1}^{(m)})^{+2}\boxin B_m$ (omitting the middle box for $p=0$) and avoids $E^{(m)}$ with margin~$2$ over $K$ (\lk{definition.19.1.9}{Definition\nobreakspace 19.1.9\null }).
This is possible, because the part of $(E^{(m)}|_K)^{\leq n-i}$ with $\abs{x_j}\leq M_{m,j}+2$ for all $j>i$ is compact (\lk{lemma.18.1.20}{Lemma\nobreakspace 18.1.20\null }, \lk{section*.1507}{Definition\nobreakspace 13.6.4\null \nobreakspace\textup{{\textup  {(2)}}\null }}).

Let $A_{m,i}$ ($1\leq i\leq n$) be the compact avoidance regions of \lk{section*.2309}{Construction\nobreakspace 19.1.12\null \nobreakspace\textup{{\textup  {(1)}}\null }} for $B_m$.
They are disjoint from $(E^{(m)})^{\leq n-i}$ over $\{e_m\}\times P\subseteq K$.
By \lk{lemma.13.4.46}{Lemma\nobreakspace 13.4.46\null } and compactness of $A_{m,i}\times\{e_m\}\times P$, choose $\varepsilon_m\in(0,1/4)$ so that $(E^{(m)})^{\leq n-i}$ is disjoint from $A_{m,i}\times(\Delta^{[m,k]}\cap\{T_{m+1}\leq\varepsilon_m\})\times P$ for every $1\leq i\leq n$.
When $p\geq1$, choose an integer $M\geq1$ with $\operatorname{Resc}_{m,m}(B_m^{+2})\subseteq D_{a_{m+1}'+M}$, and shrink $\varepsilon_m$ so that $\lambda_m\varepsilon_m\leq2^{-M}$.
Set $\lambda_{m+1}=\lambda_m\varepsilon_m$ in every case.

\emph{Step~3: rescaling the directed tail.}
Put $b^{(m+1)}=b_{\lambda^{(m,\varepsilon_m)}}\colon\DSt{k}\times[0,1]_s\to\DSt{k}$ (\lk{construction.13.5.14}{Construction\nobreakspace 13.5.14\null }) and $b_s^{(m+1)}=b^{(m+1)}(-,s)$, and let $H^{(1)}$ be the pullback of $E^{(m)}$ along the row-preserving PL map $(t,q,s)\mapsto(b_s^{(m+1)}(t),q)$ (\lk{lemma.13.5.15}{Lemma\nobreakspace 13.5.15\null }).
By \lk{section*.2280}{Theorem\nobreakspace 18.4.2\null \nobreakspace\textup{{\textup  {(ii)}}\null }}, $H^{(1)}\in\Past^+(\FlagR{n}\times\DSt{k}\times(P\times[0,1]_s))$.
It starts at $E^{(m)}$, and we put $E^{(m,1)}=H^{(1)}|_{s=1}$.
Write $\gamma_s(u)=\max\{\varepsilon_m u,\,u-s\}$.
By \lk{section*.1496}{Lemma\nobreakspace 13.5.15\null \nobreakspace\textup{{\textup  {(ii)}}\null }}, $b_s^{(m+1)}$ fixes $T_1,\ldots,T_m$, sends $T_i\mapsto\gamma_s(T_i)$ for $m+1\leq i\leq k$, fixes $\Delta^{[0,m]}=\{T_{m+1}=0\}$ pointwise, and preserves $\Delta^{[r,k]}=\{T_r=1\}$ for every $0\leq r\leq m$.

The fibre of $H^{(1)}$ at $(t,q,s)$ is the fibre of $E^{(m)}$ at $(b_s^{(m+1)}(t),q)$.
Hence, for every $r<m$ and every $s$, $H^{(1)}$ keeps the collars of $B_r$ and $\widetilde D_{r+1}^{(m)}$ over $\Delta^{[r,k]}$, the conditions of Step~1 on these boxes at $e_r$, and~\lk{section*.2359}{\textup{{\textup  {(2)}}\null }\nobreakspace \textup{{\textup  {(c)}}\null }} at index $r$.
Moreover, $E^{(m,1)}=E^{(m)}$ over $K$, and $(E^{(m,1)})^{\leq n-i}$ is disjoint from $A_{m,i}\times\Delta^{[m,k]}\times P$ for every $1\leq i\leq n$, because skeleta are detected on fibres (\lk{lemma.18.1.19}{Lemma\nobreakspace 18.1.19\null }) and $\gamma_1(T_{m+1})=\varepsilon_mT_{m+1}\leq\varepsilon_m$.

\emph{Step~4: the rescaled boundary.}
Let $p\geq1$.
Put $c_r(s)=\lambda_r$ for $1\leq r\leq m$ and $c_r(s)=\lambda_m\gamma_s(1)$ for $m+1\leq r\leq k$, set $\operatorname{Resc}_{m,0,s}=\id_{\R^n}$, and define
\[
  \operatorname{Resc}_{m,r,s}=\psi_r^n\bigl(-,c_r(s)\bigr)\circ\operatorname{Resc}_{m,r-1,s}
  \quad(1\leq r\leq k),
  \qquad
  \widetilde D_{j+1,s}=\operatorname{Resc}_{m,j,s}^{-1}(D_{j+1})
  \quad(0\leq j\leq k).
\]
Every $c_r$ is PL with $c_r(s)\geq\lambda_{m+1}>0$, so \lk{lemma.19.1.6}{Lemma\nobreakspace 19.1.6\null } shows that $(x,s)\mapsto(\operatorname{Resc}_{m,r,s}(x),s)$ is a PL homeomorphism of $\R^n\times[0,1]_s$, given for every $s$ by an odd strictly increasing function of each coordinate.
Hence the endpoints of $\widetilde D_{j+1,s}$ are PL in $s$.
For $j\geq1$, $\psi_j^n(-,c_j(s))$ fixes $D_j$ pointwise (\lk{section*.2293}{Lemma\nobreakspace 19.1.5\null \nobreakspace\textup{{\textup  {(i)}}\null }}), so $\operatorname{Resc}_{m,j,s}(\widetilde D_{j,s})=D_j\boxin D_{j+1}$, and therefore $\widetilde D_{1,s}\boxin\cdots\boxin\widetilde D_{k+1,s}$.
For $0\leq j\leq m$ we have $\widetilde D_{j+1,s}=\widetilde D_{j+1}^{(m)}$, and since $\gamma_0(1)=1$ and $\gamma_1(1)=\varepsilon_m$, the chain is $\widetilde{\mathbf D}^{(m)}$ at $s=0$ and $\widetilde{\mathbf D}^{(m+1)}$ at $s=1$.

Fix $m\leq j\leq k$, let $S_j=\operatorname{Sec}_{k-j,\eta_0}(A_\partial^{(j)},\ldots,A_\partial^{(k)})$ be formed at $d=j$ on each facet of $\partial P$, and put
\[
  f_j(t,q,s)=\bigl((\lambda_m\gamma_s(T_{j+1}(t)),\ldots,\lambda_m\gamma_s(T_k(t))),\,q\bigr)
  \qquad\bigl((t,q,s)\in\Delta^{[j,k]}\times\partial P\times[0,1]_s\bigr).
\]
This map is PL and preserves rows, since $\gamma_s$ is nondecreasing and $\gamma_s(u)=0$ if and only if $u=0$.
We claim that on the open set $\{\norm{\operatorname{Resc}_{m,j,s}(x)}_\infty>j+\tfrac12\}$,
\begin{equation}\label{eq:emod-stage-suffix-pullback}
  H^{(1)}|_{\Delta^{[j,k]}\times\partial P\times[0,1]_s}
  =\bigl((x,t,q,s)\mapsto(\operatorname{Resc}_{m,j,s}(x),f_j(t,q,s))\bigr)^*S_j.
\end{equation}
On $\Delta^{[j,k]}$ we have $T_1=\cdots=T_j=1$, so by~\lk{section*.2360}{\textup{{\textup  {(2)}}\null }\nobreakspace \textup{{\textup  {(d)}}\null }} the fibre of $H^{(1)}$ at $(t,q,s)$ is the fibre of $\operatorname{Sec}_{k,\eta_0}(\mathbf A_\partial)$ with heights $c_1(s),\ldots,c_j(s)$ followed by the heights of $f_j(t,q,s)$.
For $1\leq r\leq j$, the $r$th level of the recursion of \lk{construction.19.3.5}{Construction\nobreakspace 19.3.5\null } is
\[
  \operatorname{Glue}\bigl(A_\partial^{(r-1)},\,\operatorname{Sec}_{k-r,\eta_0}(A_\partial^{(r)},\ldots,A_\partial^{(k)}),\,1\bigr),
\]
evaluated at the point $\operatorname{Resc}_{m,r-1,s}(x)$ with first height $c_r(s)>0$.
By \lk{lemma.19.1.7}{Lemma\nobreakspace 19.1.7\null } and \lk{section*.2294}{Lemma\nobreakspace 19.1.5\null \nobreakspace\textup{{\textup  {(ii)}}\null }},
\[
  \psi_r\bigl(\norm{\operatorname{Resc}_{m,r-1,s}(x)}_\infty,c_r(s)\bigr)
  =\norm{\operatorname{Resc}_{m,r,s}(x)}_\infty
  \geq\norm{\operatorname{Resc}_{m,j,s}(x)}_\infty
  >j+\tfrac12>b_r''.
\]
Thus the outer piece of \lk{construction.19.3.2}{Construction\nobreakspace 19.3.2\null } applies; it replaces $\operatorname{Resc}_{m,r-1,s}(x)$ by $\operatorname{Resc}_{m,r,s}(x)$ and drops the height $c_r(s)$.
After $j$ levels, composition of component pullbacks (\lk{section*.1381}{Lemma\nobreakspace 13.3.3\null \nobreakspace\textup{{\textup  {(i)}}\null }}) gives~\lk{equation.19.2}{Equation\nobreakspace 19.2\null }.

By \lk{lemma.19.3.6}{Lemma\nobreakspace 19.3.6\null }, $D_{j+1}$ is collared in $S_j$ over its whole base with width $\tfrac14\eta_0$, and these face collars lie in $\{\norm{y}_\infty>j+\tfrac12\}$.
The maps $\operatorname{Resc}_{m,j,s}$ are strictly increasing in each coordinate, carry the endpoints of $\widetilde D_{j+1,s}$ to those of $D_{j+1}$, and are uniformly continuous near these endpoints for $s\in[0,1]$.
Hence~\lk{equation.19.2}{Equation\nobreakspace 19.2\null } and \lk{lemma.17.1.8}{Lemma\nobreakspace 17.1.8\null } show that the boxes $\widetilde D_{j+1,s}$ are collared with a common width in the fibres of $H^{(1)}$ over $\Delta^{[j,k]}\times\partial P\times[0,1]_s$.
At $e_j$ all heights of $f_j$ vanish, so every $y\in\R^n$ lies in one member of the fibre of $S_j$ at $f_j(e_j,q,s)$ with $\clamp_{D_{j+1}}(y)$ (\lk{lemma.19.2.9}{Lemma\nobreakspace 19.2.9\null }).
Let $x\in\R^n$; if $x\in\widetilde D_{j+1,s}$, then $x$ is its own clamp.
Otherwise the segment from $x$ to $\clamp_{\widetilde D_{j+1,s}}(x)$ avoids $\operatorname{int}(\widetilde D_{j+1,s})$ and lies in the open set of~\lk{equation.19.2}{Equation\nobreakspace 19.2\null }.
Since $\clamp_{D_{j+1}}\circ\operatorname{Resc}_{m,j,s}=\operatorname{Resc}_{m,j,s}\circ\clamp_{\widetilde D_{j+1,s}}$, Step~1 gives $x\sim_{(e_j,q,s)}\clamp_{\widetilde D_{j+1,s}}(x)$ in $H^{(1)}$.
Together with Step~3 for the indices $j<m$, this shows that $H^{(1)}$ and $(\widetilde D_{1,s}\boxin\cdots\boxin\widetilde D_{k+1,s})_{s\in[0,1]}$ form a homotopy of pairs.

We now verify the boundary conditions of \lk{hypothesis.19.4.3}{Hypothesis\nobreakspace 19.4.3\null } at $m+1$ for $E^{(m,1)}$.
For every $x\in B_m^{+2}$ and every $0\leq w\leq\lambda_{m+1}$, the choice of $M$ and \lk{section*.2293}{Lemma\nobreakspace 19.1.5\null \nobreakspace\textup{{\textup  {(i)}}\null }} give
\begin{equation}\label{eq:emod-stage-first-piece}
  \psi_{m+1}\bigl(\norm{\operatorname{Resc}_{m,m}(x)}_\infty,w\bigr)
  =\operatorname{dy}_{a_{m+1}',b_{m+1}'}\bigl(\norm{\operatorname{Resc}_{m,m}(x)}_\infty\bigr)
  <b_{m+1}'.
\end{equation}
At $w=\lambda_{m+1}$ this is $B_m^{+2}\boxin\widetilde D_{m+2}^{(m+1)}$, because $b_{m+1}'<m+2$, and~\lk{section*.2358}{\textup{{\textup  {(2)}}\null }\nobreakspace \textup{{\textup  {(b)}}\null }} follows.
For~\lk{section*.2359}{\textup{{\textup  {(2)}}\null }\nobreakspace \textup{{\textup  {(c)}}\null }} at index $m$, let $x\in B_m^{+2}\setminus\operatorname{int}(\widetilde D_{m+1}^{(m+1)})$ and $u=(t,q)\in\Delta^{[m,k]}\times\partial P$.
The segment from $x$ to its clamp stays in this region.
In~\lk{equation.19.2}{Equation\nobreakspace 19.2\null } with $j=m$ and $s=1$, the first height is $\lambda_{m+1}T_{m+1}(t)\leq\lambda_{m+1}$, so by~\lk{equation.19.3}{Equation\nobreakspace 19.3\null } the image of the segment lies in the first piece $\operatorname{ext}(A_\partial^{(m)})$ of $S_m$ (\lk{construction.19.3.2}{Construction\nobreakspace 19.3.2\null }).
This family is clamp-invariant beyond $D_{m+1}$ (\lk{section*.2103}{Lemma\nobreakspace 17.1.39\null \nobreakspace\textup{{\textup  {(i)}}\null }}), so Step~1 gives $x\sim_u\clamp_{\widetilde D_{m+1}^{(m+1)}}(x)$ in $E^{(m,1)}$.
On $\Delta^{[m+1,k]}$ the heights are $\lambda_1,\ldots,\lambda_{m+1},\lambda_{m+1}T_{m+2},\ldots,\lambda_{m+1}T_k$, which is~\lk{section*.2360}{\textup{{\textup  {(2)}}\null }\nobreakspace \textup{{\textup  {(d)}}\null }}.

\emph{Step~5: collaring $B_m$.}
By Step~3, $(E^{(m,1)})^{\leq n-i}$ is disjoint from $A_{m,i}\times\Delta^{[m,k]}\times P$ for every $1\leq i\leq n$.
Set $\delta_0=\tfrac1{16}$ when $m=0$.
When $m\geq1$, closedness of the skeleta (\lk{lemma.13.4.46}{Lemma\nobreakspace 13.4.46\null }) and compactness of the sets $A_{m,i}$ extend this to $\{T_m\geq1-2\delta_m\}\times P$ for some $\delta_m\in(0,1/8)$.
Choose $\delta\in(0,1/4)$ smaller than the $\ell^\infty$-distance from $\partial B_m$ to $B_{m-1}^{+2}$ and, when $p\geq1$, to $(\widetilde D_{m+1}^{(m+1)})^{+2}$, and choose $\tilde\eta_m\in(0,\delta/16)$.
Apply \lk{lemma.19.1.14}{Lemma\nobreakspace 19.1.14\null } to $E^{(m,1)}$ and $B_m$ with $\varepsilon=\tilde\eta_m$, and let $H^{(2)}$ be the resulting homotopy from $E^{(m,1)}$ to $E^{(m,2)}$.
At $E^{(m,2)}$, $B_m$ is collared over $\{T_m\geq1-\delta_m\}\times P$ with width $\tilde\eta_m$ (\lk{section*.2318}{Lemma\nobreakspace 19.1.14\null \nobreakspace\textup{{\textup  {(iii)}}\null }}).

By \lk{section*.2316}{Lemma\nobreakspace 19.1.14\null \nobreakspace\textup{{\textup  {(i)}}\null }}, $H^{(2)}$ is constant on $B_{m-1}^{+2}$ and, for $m\geq1$, over $\{T_m\leq1-\tfrac32\delta_m\}\supseteq\Delta^{[0,m-1]}$.
For $r<m$, the first region contains the collars of $B_r$ and, after shrinking their widths, those of $\widetilde D_{r+1}^{(m+1)}$, as well as $B_r^{+2}$, and the second contains $e_r$.
Hence $H^{(2)}$ keeps all conditions of index $r<m$.
When $p\geq1$, $H^{(2)}$ is constant over $\Delta^{[m,k]}\times\partial P$ by~\lk{section*.2359}{\textup{{\textup  {(2)}}\null }\nobreakspace \textup{{\textup  {(c)}}\null }} at index $m$ and \lk{section*.2317}{Lemma\nobreakspace 19.1.14\null \nobreakspace\textup{{\textup  {(ii)}}\null }}.
With the constant chain $\widetilde{\mathbf D}^{(m+1)}$ it is therefore a homotopy of pairs that keeps the boundary conditions at $m+1$.

\emph{Step~6: dyadic exhaustion onto $B_m$.}
Apply \lk{lemma.19.1.10}{Lemma\nobreakspace 19.1.10\null } at index~$m$ to $E^{(m,2)}$ and $B_m$ with $a_i=M_{m,i}+\tfrac14\tilde\eta_m$, $b_i=M_{m,i}+\tfrac12\tilde\eta_m$, $\varepsilon_*=\tfrac12$, and, in place of $\delta_m$, the parameter $\delta_m'=\tfrac23\delta_m$.
Its hypotheses hold.
Indeed, $N_m(1/2)\subseteq\{T_m\geq1-\delta_m\}\times P$, where $B_m$ has collar width $\tilde\eta_m$, and $\BZoom^{\mathrm{row}}_m\subseteq K$.
Over $K$ the box $B_m$ avoids $E^{(m,1)}=E^{(m)}$ with margin~$2$, and the cutoff map carries $(E^{(m,2)})^{\leq n-i}$ into $(E^{(m,1)})^{\leq n-i}$ (\lk{section*.2320}{Lemma\nobreakspace 19.1.14\null \nobreakspace\textup{{\textup  {(iv)}}\null }\nobreakspace\textup{{\textup  {(a)}}\null }}) and moves each coordinate by less than $\delta/8$ (\lk{section*.2312}{Lemma\nobreakspace 19.1.13\null \nobreakspace\textup{{\textup  {(i)}}\null }}), so $B_m$ avoids $E^{(m,2)}$ with margin $\tfrac12\tilde\eta_m$ over $\BZoom^{\mathrm{row}}_m$.
Let $H^{(3)}$ be the resulting homotopy from $E^{(m,2)}$ to $E^{(m+1)}$.

By \lk{section*.2304}{Lemma\nobreakspace 19.1.10\null \nobreakspace\textup{{\textup  {(ii)}}\null }}, $H^{(3)}$ is constant on $\prod_{i=1}^n[-a_i,a_i]=B_m^{+\frac14\tilde\eta_m}$, over $\Delta^{[m+1,k]}$, and, for $m\geq1$, over $\{T_m\leq1-2\delta_m'\}\supseteq\Delta^{[0,m-1]}$.
As in Step~5, it keeps all conditions of index $r<m$.
The face collars of $B_m$ of width $\eta_m^*=\tfrac14\tilde\eta_m$ lie in $B_m^{+\frac14\tilde\eta_m}$, so $B_m$ is collared in $E^{(m+1)}$ over $\Delta^{[m,k]}\times P$ with width $\eta_m^*$.
By \lk{section*.2306}{Lemma\nobreakspace 19.1.10\null \nobreakspace\textup{{\textup  {(iv)}}\null }}, $E^{(m+1)}$ is $\operatorname{ext}(E^{(m,2)}\|_{B_m\times\BZoom^{\mathrm{row}}_m})$ over $\BZoom^{\mathrm{row}}_m\supseteq\{e_m\}\times P$.
This family is invariant under translation in $x_i$ beyond the faces $x_i=\pm M_{m,i}$ (\lk{section*.2072}{Lemma\nobreakspace 17.1.14\null \nobreakspace\textup{{\textup  {(ii)}}\null }}), so clamping one coordinate at a time gives $x\sim_{(e_m,q)}\clamp_{B_m}(x)$ for every $x\in\R^n$ and every $q\in P$.
By Step~1, $B_m$ satisfies~\textup{(S-Esc)} at $e_m$, and~\lk{section*.2355}{\textup{{\textup  {(1)}}\null }} holds at $m+1$.

Let $p\geq1$, and put $D=\widetilde D_{m+1}^{(m+1)}$.
Since $H^{(3)}$ is constant over $\Delta^{[m+1,k]}$, it keeps~\lk{section*.2360}{\textup{{\textup  {(2)}}\null }\nobreakspace \textup{{\textup  {(d)}}\null }} and the conditions on $\widetilde D_{j+1}^{(m+1)}$ for $j>m$.
Since it is constant on $B_m\supseteq D^{+2}$, it keeps a collar of $D$ over $\Delta^{[m,k]}\times\partial P$.
It remains to treat the clamps to $D$.
The fibre of $H^{(3)}$ at $(u,s)$ is the pullback of the fibre of $E^{(m,2)}$ at $u$ along a map $\phi=\prod_{i=1}^n\psi_{a_i,b_i}(-,w)$ (\lk{section*.2302}{Construction\nobreakspace 19.1.8\null \nobreakspace\textup{{\textup  {(3)}}\null }}), where $w$ depends only on $(u,s)$.
Since $D\subseteq\prod_{i=1}^n[-a_i,a_i]$, the map $\phi$ fixes $D$ pointwise and $\clamp_D\circ\phi=\clamp_D$ (\lk{lemma.19.1.7}{Lemma\nobreakspace 19.1.7\null }).
In particular, $\phi$ maps $\R^n\setminus\operatorname{int}(D)$ into itself, and it maps $B_m^{+2}$ into itself because $b_i-a_i\leq1$ gives $\abs{\phi(x)_i}\leq\abs{x_i}$ (\lk{section*.2294}{Lemma\nobreakspace 19.1.5\null \nobreakspace\textup{{\textup  {(ii)}}\null }}).
For $x\in B_m^{+2}\setminus\operatorname{int}(D)$ and $u\in\Delta^{[m,k]}\times\partial P$, the segment from $x$ to $\clamp_D(x)$ is therefore mapped into $B_m^{+2}\setminus\operatorname{int}(D)$, where every point satisfies $z\sim_u\clamp_D(z)$ in $E^{(m,2)}$, and Step~1 gives $x\sim_{(u,s)}\clamp_D(x)$ in $H^{(3)}$.
At $u=(e_m,q)$ the same argument applies to every $x\in\R^n$.
Hence $H^{(3)}$ with the constant chain $\widetilde{\mathbf D}^{(m+1)}$ is a homotopy of pairs, and $E^{(m+1)}$ satisfies the boundary conditions of \lk{hypothesis.19.4.3}{Hypothesis\nobreakspace 19.4.3\null } at $m+1$.
\end{proof}

\begin{lemma}[Enlarging moving box chains over a prism]
\label{lem:emod-box-chain-prism-expansion}
Let $n\geq1$, let $k\geq0$, and let $Q$ be a compact polyhedron (\lk{definition.11.1.6}{Definition\nobreakspace 11.1.6\null }).
For every $0\leq r\leq k$, let
\[
 A_r(q)=\prod_{i=1}^n[a_{r,i}^-(q),a_{r,i}^+(q)],
 \qquad
 B_r(q)=\prod_{i=1}^n[b_{r,i}^-(q),b_{r,i}^+(q)]
\]
be boxes with PL endpoints on $Q$ (\lk{notation.17.1.2}{Notation\nobreakspace 17.1.2\null }).
Suppose that for every $q\in Q$,
\[
 A_0(q)\boxin\cdots\boxin A_k(q),\qquad
 B_0(q)\boxin\cdots\boxin B_k(q),\qquad
 A_r(q)\subseteq B_r(q)\quad(0\leq r\leq k).
\]
Then there exist boxes $C_r(q,s)$ with PL endpoints on $Q\times[0,1]$ such that
\[
 C_r(q,0)=A_r(q),\qquad C_r(q,1)=B_r(q),\qquad
 A_r(q)\subseteq C_r(q,s)\subseteq B_r(q)
\]
and $C_0(q,s)\boxin\cdots\boxin C_k(q,s)$ for every $(q,s)\in Q\times[0,1]$.
If $A_r(q)\boxin B_r(q)$ and $s>0$, then $A_r(q)\boxin C_r(q,s)$.
For every $M>0$ with $M>\abs{b_{r,i}^\pm(q)-a_{r,i}^\pm(q)}$ for all $r$, $i$, $q$, and both signs, the boxes $C_r(q,s)$ can be chosen so that each of their endpoints differs from the corresponding endpoint of $A_r(q)$ by at most $Ms$, by formulas that commute with restriction to every subpolyhedron of $Q$ for the same $M$.
\end{lemma}
\begin{proof}[prf:emod-box-chain-prism-expansion]
Let $M>0$ exceed every $a_{r,i}^-(q)-b_{r,i}^-(q)$ and every $b_{r,i}^+(q)-a_{r,i}^+(q)$; such $M$ exist because $Q$ is compact.
Define $C_r(q,s)$ by its endpoints
\[
 c_{r,i}^-(q,s)=\max\{a_{r,i}^-(q)-Ms,b_{r,i}^-(q)\},
 \qquad
 c_{r,i}^+(q,s)=\min\{a_{r,i}^+(q)+Ms,b_{r,i}^+(q)\}.
\]
On each prism over a simplex of linearity for all endpoints, cut along the hyperplanes where the two affine branches of each maximum or minimum agree (\lk{proposition.A.11.5}{Proposition\nobreakspace A.11.5\null }).
The displayed functions are affine on each resulting cell, hence PL (\lk{proposition.A.11.2}{Proposition\nobreakspace A.11.2\null }).
They have the stated values at $s=0$ and $s=1$, differ from $a_{r,i}^\pm$ by at most $Ms$, and satisfy $b_{r,i}^-\leq c_{r,i}^-\leq a_{r,i}^-<a_{r,i}^+\leq c_{r,i}^+\leq b_{r,i}^+$.
If $A_r(q)\boxin B_r(q)$ and $s>0$, the two comparisons $c_{r,i}^-<a_{r,i}^-$ and $a_{r,i}^+<c_{r,i}^+$ are strict.
For $r<k$ the two lower endpoint inequalities $a_{r+1,i}^-<a_{r,i}^-$ and $b_{r+1,i}^-<b_{r,i}^-$ imply $c_{r+1,i}^-<c_{r,i}^-$, since the same shift $-Ms$ is used at both indices.
The two upper endpoint inequalities $a_{r,i}^+<a_{r+1,i}^+$ and $b_{r,i}^+<b_{r+1,i}^+$ likewise imply $c_{r,i}^+<c_{r+1,i}^+$.
These inequalities hold on every affine simplex of a subdivision for the displayed PL functions.
Restriction with the same $M$ preserves the formulas and all inequalities.
\end{proof}

\begin{theorem}[Forgetting the core chain is an equivalence]
\label{thm:emod-right-bridge}
For every $n\geq0$ and every $k\geq0$, the forgetful map $\pi_{\mathrm{Esc},k}\colon\abs{\CoreCh_k}\to\PastR[+]{n}_k$ of \lk{construction.19.2.5}{Construction\nobreakspace 19.2.5\null } and \lk{convention.19.2.8}{Convention\nobreakspace 19.2.8\null } is an equivalence of spaces.
\end{theorem}
\begin{proof}[prf:emod-right-bridge]
For $n=0$, both simplicial sets are points (\lk{convention.19.2.8}{Convention\nobreakspace 19.2.8\null }); assume $n\geq1$.
Both $\CoreCh_k$ (\lk{lemma.19.2.10}{Lemma\nobreakspace 19.2.10\null }) and $\Past^+(\FlagR{n}\times\DSt{k}\times\Delta^\bullet)$ (\lk{section*.2279}{Theorem\nobreakspace 18.4.2\null \nobreakspace\textup{{\textup  {(i)}}\null }}) are Kan complexes.
By the Kan case of \lk{lemma.14.1.4}{Lemma\nobreakspace 14.1.4\null }, it suffices, for every $p\geq0$ and every commutative square
\[
  \dg{179}{161.25296pt}{30.02267pt}{26.8369pt}
\]
to deform it through commutative squares to one admitting the dashed lift (the boundary data are vacuous for $p=0$).
Every simplicial homotopy of the upper map extends to a homotopy of the square, because the lower right corner is a Kan complex.
A homotopy of pairs (\lk{definition.19.4.2}{Definition\nobreakspace 19.4.2\null }) gives a homotopy of the square by pullback to the simplices of the shuffle triangulation of $\Delta^p\times\Delta^1$.

\emph{Step~0: boundary rectification and reduction to $\operatorname{Sec}_{k,\eta_0}$.}
When $p\geq1$, lift $\mathbf B_\partial$ along the trivial Kan fibration $\Chart_k^{\mathrm{box}}\to\operatorname{BoxCh}_k$ to a map $\phi\colon\partial\Delta^p\to\Chart_k^{\mathrm{box}}$ (\lk{lemma.17.1.26}{Lemma\nobreakspace 17.1.26\null }).
The product decomposition of \lk{lemma.19.2.10}{Lemma\nobreakspace 19.2.10\null } turns the upper map together with $\phi$ into a pair $(\phi,E')$ with $E'\colon\partial\Delta^p\to\CoreCh_k^{\mathrm{fix}}$.
Since $\Chart_k^{\mathrm{box}}$ is a contractible Kan complex, $\phi$ is homotopic to the identity chart.
Keeping $E'$ constant along this homotopy and forgetting the chart deforms the upper map to $E'$, so we may assume $\mathbf B_\partial=(D_1\boxin\cdots\boxin D_{k+1})$.

Put $\mathbf A_\partial=\pi_{\mathrm{Stair},k}^{\mathrm{fix}}(E|_{\partial\Delta^p})$ (\lk{construction.19.2.7}{Construction\nobreakspace 19.2.7\null }).
Choose $\eta_0\in(0,1/4)$ such that, on every facet of $\partial\Delta^p$, $\mathbf A_\partial$ is a simplex of $\mathrm{St}_{k,\eta_0}^{\mathrm{fix}}$ and, for every $0\leq m\leq k$, $D_{m+1}$ is collared in $E$ over $\Delta^{[m,k]}$ with two-sided normal collar width $\eta_0$.
By \lk{section*.2352}{Lemma\nobreakspace 19.3.7\null \nobreakspace\textup{{\textup  {(ii)}}\null }}, $E|_{\partial\Delta^p}$ deforms in $\CoreCh_k^{\mathrm{fix}}$ through $2k$ simplicial homotopies compatible with faces to $\operatorname{Sec}_{k,\eta_0}(\mathbf A_\partial)$.
Extending them to the square gives $E^{(0)}$ with $E^{(0)}|_{\partial\Delta^p}=\operatorname{Sec}_{k,\eta_0}(\mathbf A_\partial)$ and $\widetilde{\mathbf D}^{(0)}=(D_1\boxin\cdots\boxin D_{k+1})$, so \lk{hypothesis.19.4.3}{Hypothesis\nobreakspace 19.4.3\null } holds at $m=0$ with $\lambda_0=1$.
For $p=0$, put $E^{(0)}=E$, $\eta_0=\tfrac18$, and $\lambda_0=1$.

\emph{Steps $0\leq m<k$.}
Iterating \lk{lemma.19.4.4}{Lemma\nobreakspace 19.4.4\null } for $m=0,1,\ldots,k-1$ yields $E^{(k)}$, constant nested boxes $B_0\boxin\cdots\boxin B_{k-1}$, widths $\eta_r^*>0$, and $\widetilde{\mathbf D}^{(k)}$ satisfying \lk{hypothesis.19.4.3}{Hypothesis\nobreakspace 19.4.3\null } at $m=k$.

\emph{Step~$k$: adding $B_k$.}
When $k=0$, put $B_{-1}^{+2}=D_1$.
When $p\geq1$, put $A_r=\widetilde D_{r+1}^{(k)}$ for $0\leq r\leq k$.
Put $B_{\mathrm{in}}=A_k^{+2}$ when $p\geq1$ and $B_{\mathrm{in}}=B_{k-1}^{+2}$ when $p=0$.
In either case $B_{k-1}^{+2}\subseteq B_{\mathrm{in}}$, by \lk{section*.2358}{\textup{{\textup  {(2)}}\null }\nobreakspace \textup{{\textup  {(b)}}\null }} for $k\geq1$ and $A_0=D_1$ for $k=0$.
Apply \lk{lemma.19.1.15}{Lemma\nobreakspace 19.1.15\null } to $E^{(k)}$ and $B_{\mathrm{in}}$ to obtain a box $B_k$ with $B_{\mathrm{in}}\boxin B_k$ and two homotopies joining $E^{(k)}$ to $E^{\mathrm{end}}$.
By \lk{section*.2323}{Lemma\nobreakspace 19.1.15\null \nobreakspace\textup{{\textup  {(i)}}\null }}, both homotopies are constant on $B_{\mathrm{in}}$ and, when $k\geq1$, over $\Delta^{[0,k-1]}$.
The first region contains the collars of $B_r$ of width $\eta_r^*$ for $r<k$, and the second contains $e_r$, so $E^{\mathrm{end}}$ keeps the conditions of~\lk{section*.2355}{\textup{{\textup  {(1)}}\null }}.
By \lk{section*.2325}{Lemma\nobreakspace 19.1.15\null \nobreakspace\textup{{\textup  {(iii)}}\null }}, $B_k$ is collared in $E^{\mathrm{end}}$ over $\{e_k\}\times\Delta^p$ and satisfies~\textup{(S-Esc)} at $e_k$.
Hence $(\mathbf B,E^{\mathrm{end}})\in(\CoreCh_k)_p$ for $\mathbf B=(B_0\boxin\cdots\boxin B_k)$, with~\textup{(S-Box)} given by \lk{section*.2089}{Lemma\nobreakspace 17.1.29\null \nobreakspace\textup{{\textup  {(ii)}}\null }}.
For $p=0$, this pair is the required lift.

Suppose $p\geq1$.
For a family $H$, a point $u$ of its base, and $x,y\in\R^n$, write $x\sim_u y$ in $H$ if $x$ and $y$ lie in one member of the fibre of $H$ at $u$.
By~\lk{section*.2357}{\textup{{\textup  {(2)}}\null }\nobreakspace \textup{{\textup  {(a)}}\null }} and \lk{lemma.19.2.9}{Lemma\nobreakspace 19.2.9\null } on every facet of $\partial\Delta^p$, we have $x\sim_{(e_k,q)}\clamp_{A_k}(x)$ in $E^{(k)}$ for every $x\in\R^n$ and every $q\in\partial\Delta^p$.
Hence both homotopies are constant over $\{e_k\}\times\partial\Delta^p$ (\lk{section*.2324}{Lemma\nobreakspace 19.1.15\null \nobreakspace\textup{{\textup  {(ii)}}\null }}).
They are therefore constant over every $\{e_r\}\times\partial\Delta^p$ and on $A_k^{+2}$, which contains the face collars of $A_0,\ldots,A_k$ of width less than~$2$.
By \lk{lemma.19.2.9}{Lemma\nobreakspace 19.2.9\null }, applied to the pullbacks along affine maps $\Delta^q\to\partial\Delta^p\times[0,1]$, both homotopies together with the constant chain $(A_0\boxin\cdots\boxin A_k)$ are homotopies of pairs.
We claim that, for every $0\leq r\leq k$, every $x\in B_r^{+2}$, and every $u\in\Delta^{[r,k]}\times\partial\Delta^p$,
\begin{equation}\label{eq:emod-right-bridge-clamp}
  x\sim_u\clamp_{A_r}(x)\quad\text{in }E^{\mathrm{end}}.
\end{equation}
For $r=k$ this was just shown.
Let $r<k$ and $x\notin A_r$.
The segment from $x$ to $\clamp_{A_r}(x)$ lies in $B_r^{+2}\setminus\operatorname{int}(A_r)$, and all its points have the same clamp.
By~\lk{section*.2359}{\textup{{\textup  {(2)}}\null }\nobreakspace \textup{{\textup  {(c)}}\null }} the segment lies over $u$ in one member of $E^{(k)}$.
The homotopies are constant on $B_r^{+2}\subseteq B_{\mathrm{in}}$, so this connected segment lies in one member of the fibre of $E^{\mathrm{end}}$ at $u$.

\emph{Final step: expanding the boundary boxes.}
Put $E_\partial=E^{\mathrm{end}}|_{\partial\Delta^p}$.
Both chains are constant over $\partial\Delta^p$, and $A_r\subseteq B_r$ by~\lk{section*.2358}{\textup{{\textup  {(2)}}\null }\nobreakspace \textup{{\textup  {(b)}}\null }} and the choice of $B_k$.
By \lk{lemma.19.4.5}{Lemma\nobreakspace 19.4.5\null } over a point, there are boxes $C_r(s)$ with PL endpoints on $[0,1]$ such that $C_r(0)=A_r$, $C_r(1)=B_r$, and
\[
  C_0(s)\boxin\cdots\boxin C_k(s),
  \qquad A_r\subseteq C_r(s)\subseteq B_r.
\]
Choose $\eta\in(0,2)$ such that, for every $0\leq r\leq k$, $A_r$ is collared with width $\eta$ in the fibres of $E_\partial$ over $\Delta^{[r,k]}\times\partial\Delta^p$ (\lk{lemma.17.1.11}{Lemma\nobreakspace 17.1.11\null }).

We show that $C_r(s)$ is collared with width $\eta$ in the same fibres.
Let $u\in\Delta^{[r,k]}\times\partial\Delta^p$, let $(J,\epsilon)$ be a face of $C_r(s)$, let $j\in J$, and let $y,y'\in W_{J,\eta}^\epsilon(C_r(s))$ differ only in the $j$th coordinate (\lk{definition.17.1.4}{Definition\nobreakspace 17.1.4\null }).
Both points lie in $B_r^{+2}$, because $\eta<2$ and $C_r(s)\subseteq B_r$.
Let $a$ and $c$ be the $j$th endpoints of $A_r$ and $C_r(s)$ with sign $\epsilon_j$.
Then $\epsilon_j(y_j-a)\geq\epsilon_j(y_j-c)>-\eta$, and the same holds for $y'$.
Thus $\clamp_{A_r}(y)$ and $\clamp_{A_r}(y')$ differ at most in the $j$th coordinate, which is at distance less than $\eta$ from $a$ in both points.
The segment between them lies in the face collar of $A_r$ of width $\eta$ for $j$ and the other coordinates in which these points meet an endpoint of $A_r$.
By~\lk{equation.19.4}{Equation\nobreakspace 19.4\null } and the collar of $A_r$,
\[
  y\sim_u\clamp_{A_r}(y)\sim_u\clamp_{A_r}(y')\sim_u y'\quad\text{in }E_\partial.
\]
Hence $C_r(s)$ has the claimed collar (\lk{section*.2057}{Lemma\nobreakspace 17.1.7\null \nobreakspace\textup{{\textup  {(i)}}\null }}).

Now let $u=(e_r,q)$ and $x\in\R^n$.
Since $(A_0\boxin\cdots\boxin A_k)$ is a core chain for $E_\partial$ on every facet, every point is related to its clamp to $A_r$ (\lk{lemma.19.2.9}{Lemma\nobreakspace 19.2.9\null }).
As $\clamp_{A_r}\circ\clamp_{C_r(s)}=\clamp_{A_r}$, this gives $x\sim_u\clamp_{A_r}(x)\sim_u\clamp_{C_r(s)}(x)$.

By \lk{lemma.19.2.9}{Lemma\nobreakspace 19.2.9\null }, the boxes $C_r(s)$ and the pullback of $E_\partial$ form a core chain on every shuffle simplex of $\partial\Delta^p\times\Delta^1$, and these core chains agree on common faces.
They form a homotopy of the upper map over the constant family $E_\partial$, from $(A_0\boxin\cdots\boxin A_k)$ to $\mathbf B$.
At its end, $(\mathbf B,E^{\mathrm{end}})$ is the required lift.
Hence $\pi_{\mathrm{Esc},k}$ is an equivalence.
\end{proof}

\begin{remark}[Empty strict fibres of the core-chain projection]
\label{rem:emod-empty-strict-fibres}
Even at $k=0$, the strict fibre of $\pi_{\mathrm{Esc},0}\colon\CoreCh_0\to\Past^+(\FlagR{n}\times\Delta^\bullet)$ over $Y\in\Past^+(\FlagR{n})$ can be empty.
Indeed, \textup{(S-Esc)} requires $Y$ to be invariant under translation in each coordinate $x_i$ on its two coordinate ends beyond the corresponding faces of a compact box $B_0$, whereas a general flag-compact diagram is only carried into $\Past(\FlagR{n})$ by a PL flag homeomorphism (\lk{definition.13.6.3}{Definition\nobreakspace 13.6.3\null }).
For example, in $\R^2$, let $Y$ be the stratification by the diagonal $\{x_1=x_2\}$ and its two complementary open half-planes; the PL flag homeomorphism $(x_1,x_2)\mapsto(x_1-x_2,x_2)$ carries $Y$ to the compact pasting diagram $\{x_1=0\}\subset\R^2$, so $Y\in\Past^+(\FlagR{2})$, yet for every $R>0$ a small translation in $x_2$ at $(R+1,R+1)$ leaves $\{x_1=x_2\}$ inside $\{x_2>R\}$, so $Y$ is not an outward continuation from a compact box and the strict fibre of $\pi_{\mathrm{Esc},0}$ over $Y$ is empty.
\lk{theorem.19.4.6}{Theorem\nobreakspace 19.4.6\null } shows that the \emph{homotopy} fibres of $\pi_{\mathrm{Esc},k}$ are contractible for every $k\geq0$: every escape family deforms inside $\Past^+(\FlagR{n}\times\DSt{k}\times\Delta^\bullet)$ onto one carrying a core chain.
\end{remark}

\section{Active and inert morphisms}\label{sec:emod-active-inert}

The comparison $\pi_{\mathrm{Stair}}\circ\pi_{\mathrm{Esc}}^{-1}$ restricts to the active inclusion on compact families (\lk{lemma.19.5.1}{Lemma\nobreakspace 19.5.1\null }), sends locally $T_1$-constant families to inert morphisms (\lk{lemma.19.5.4}{Lemma\nobreakspace 19.5.4\null }), and sends box-chart zooms to box zooms (\lk{proposition.19.5.5}{Proposition\nobreakspace 19.5.5\null }, \lk{lemma.19.5.8}{Lemma\nobreakspace 19.5.8\null }).

\begin{lemma}[The escape comparison restricts to the active inclusion on compact families]
\label{lem:emod-active-compatibility}
For every $n\geq0$, the diagram in $\Fun(\Delta_{\inj}^{\op},\Spa)$
\[
  \dg{180}{249.50519pt}{35.62326pt}{35.62326pt}
\]
commutes, where $\mathrm{inc}$ is the inclusion of \lk{theorem.18.1.1}{Theorem\nobreakspace 18.1.1\null }.
The map $\mathrm{act}$ is $\Stair(\iota_{\mathrm{act}})$ under the equivalence $\PastR{n}\simeq\Stair(\const_{\Delta^{\op}}(\PastR{n}))$ that forgets $\beta$ in \lk{construction.7.1.33}{Construction\nobreakspace 7.1.33\null }.
Here $\iota_{\mathrm{act}}\colon\const_{\Delta^{\op}}(\PastR{n})\to\NestR{n}$ is adjoint to the inverse of the equivalence $\NestR{n}[\bullet,0]\simeq\PastR{n}_\bullet$ of \lk{corollary.17.1.43}{Corollary\nobreakspace 17.1.43\null }.
\end{lemma}
\begin{proof}[prf:emod-active-compatibility]
For $n=0$, every space is terminal; assume $n\geq1$.

\emph{Step~1: $\mathrm{ext}$ and the projection $p$ to compact families are objectwise weak equivalences.}
Keep $\sNest^{\mathrm{act}}\subseteq\sNest$ (\lk{definition.17.1.46}{Definition\nobreakspace 17.1.46\null }, \lk{lemma.17.5.2}{Lemma\nobreakspace 17.5.2\null }), and define the strict subobject $\CoreCh^{\mathrm{act}}_\bullet\subseteq\CoreCh_\bullet$ in $\Fun(\Delta_{\inj}^{\op},\sSet)$ whose $p$-simplices in degree~$k$ are the pairs $(\mathbf B,E)\in(\CoreCh_k)_p$ with $E\in\Past(\FlagR{n}\times\DSt{k}\times\Delta^p)$ satisfying $E=\operatorname{ext}(E\|_{B_0})$ on $\R^n\times\DSt{k}\times\Delta^p$.
Let
\[
  p_k\colon\CoreCh^{\mathrm{act}}_k\longrightarrow\Past(\FlagR{n}\times\DSt{k}\times\Delta^\bullet),
  \qquad
  (\mathbf B,E)\longmapsto E,
\]
so that $\mathrm{inc}_k\circ p_k=\pi_{\mathrm{Esc},k}|_{\CoreCh^{\mathrm{act}}_k}$.
Outward continuation defines a strict natural transformation in $\Fun(\Delta^{\op}\times\Delta_{\inj}^{\op},\sSet)$ (\lk{lemma.17.1.40}{Lemma\nobreakspace 17.1.40\null }, \lk{lemma.17.5.1}{Lemma\nobreakspace 17.5.1\null }),
\[
  \mathrm{ext}\colon\sNest^{\mathrm{act}}\longrightarrow\const_{\Delta_{\inj}^{\op}}\bigl(\Past(\FlagR{n}\times\DSt{\bullet}\times\Delta^\bullet)\bigr),
  \qquad
  (\mathbf B,E)\longmapsto\operatorname{ext}(E)=\operatorname{ext}(E\|_{B_0}),
\]
whose $b=0$ component is $\mathrm{ext}_0\colon\sNest_{\bullet,0}\to\Past(\FlagR{n}\times\DSt{\bullet}\times\Delta^\bullet)$ (\lk{corollary.17.1.43}{Corollary\nobreakspace 17.1.43\null }).

For all $a,b\geq0$, define the fixed-cube section $j_{a,b}\colon\Norm_{n,a}\to\sNest^{\mathrm{act}}_{a,b}$ by $F\mapsto((D_1\boxin\cdots\boxin D_{b+1}),\,\operatorname{ext}(F)\|_{D_{b+1}})$, and for every $k\geq0$, define $j_k\colon\Norm_{n,k}\to\CoreCh^{\mathrm{act}}_k$ by $F\mapsto((D_1\boxin\cdots\boxin D_{k+1}),\,\operatorname{ext}(F))$.
Pullback along charts (\lk{lemma.17.1.19}{Lemma\nobreakspace 17.1.19\null }, \lk{section*.2069}{Lemma\nobreakspace 17.1.13\null \nobreakspace\textup{{\textup  {(ii)}}\null }}) yields strict simplicial isomorphisms
\[
  \sNest^{\mathrm{act}}_{a,b}\mathop{\times}_{\operatorname{BoxCh}_b}\Chart_b^{\mathrm{box}}\cong\Chart_b^{\mathrm{box}}\times\Norm_{n,a},
  \qquad
  \CoreCh^{\mathrm{act}}_k\mathop{\times}_{\operatorname{BoxCh}_k}\Chart_k^{\mathrm{box}}\cong\Chart_k^{\mathrm{box}}\times\Norm_{n,k},
\]
under which $j_{a,b}$ and $j_k$ factor as inclusions at the identity charts in $\Chart^{\mathrm{box}}_b$ and $\Chart^{\mathrm{box}}_k$ followed by the chart-forgetting projections.
Because $\Chart_b^{\mathrm{box}}\to\operatorname{BoxCh}_b$ and $\Chart_k^{\mathrm{box}}\to\operatorname{BoxCh}_k$ are trivial Kan fibrations between contractible Kan complexes (\lk{lemma.17.1.26}{Lemma\nobreakspace 17.1.26\null }), both $j_{a,b}$ and $j_k$ are weak equivalences (\lk{proposition.A.9.10}{Proposition\nobreakspace A.9.10\null }).
By \lk{section*.2104}{Lemma\nobreakspace 17.1.39\null \nobreakspace\textup{{\textup  {(ii)}}\null }}, we have the strict equalities
\[
  \mathrm{ext}_{a,b}\circ j_{a,b}=(\mathrm{ext}_0\circ j)_a,
  \qquad
  p_k\circ j_k=(\mathrm{ext}_0\circ j)_k,
\]
where $j\colon\sNest^{\mathrm{fix}}_{\bullet,0}=\Norm_{n,\bullet}\to\sNest_{\bullet,0}$ is the fixed-cube inclusion of \lk{lemma.17.1.42}{Lemma\nobreakspace 17.1.42\null }.
By \lk{lemma.17.1.42}{Lemma\nobreakspace 17.1.42\null }, $\mathrm{ext}_0\circ j$ is simplicially homotopic in every directed degree to the interior isomorphism $\operatorname{int}$, hence is an objectwise weak equivalence.
By two-out-of-three, $\mathrm{ext}_{a,b}$ and $p_k$ are weak equivalences for all $a,b,k\geq0$.

\emph{Step~2: $\mathrm{act}$ is the staircase of the extension of $\abs{\sNest^{\mathrm{act}}}\to\NestR{n}$.}
By \lk{theorem.17.5.6}{Theorem\nobreakspace 17.5.6\null }, $\abs{\sNest^{\mathrm{act}}}$ lies in $\Cat_{\mathrm{qu}}(\Fun(\Delta^{\op},\Spa))$ and the inclusion $\abs{\sNest^{\mathrm{act}}}\to\NestR{n}|_{\Delta^{\op}\times\Delta_{\inj}^{\op}}$ is quasi-unital.
By \lk{section*.1638}{Lemma\nobreakspace 14.2.6\null \nobreakspace\textup{{\textup  {(ii)}}\null }}, the equivalence $\abs{\mathrm{ext}}^{-1}\colon\const_{\Delta_{\inj}^{\op}}(\PastR{n}_\bullet)\xrightarrow{\simeq}\abs{\sNest^{\mathrm{act}}}$ of Step~1 is quasi-unital.
Composing it with the inclusion and applying \lk{section*.3096}{Proposition\nobreakspace A.4.2\null \nobreakspace\textup{{\textup  {(i)}}\null }} yields a unique extension $\const_{\Delta^{\op}}(\PastR{n}_\bullet)\to\NestR{n}$ whose value at $b=0$ is the inverse $\PastR{n}_\bullet\xrightarrow{\simeq}\NestR{n}[\bullet,0]$ of the equivalence of \lk{corollary.17.1.43}{Corollary\nobreakspace 17.1.43\null }.
By $\const_{\Delta^{\op}}\dashv\ev_{[0]}$, this extension is $\iota_{\mathrm{act}}$.
In $\mathrm{St}_k$ (\lk{construction.7.1.33}{Construction\nobreakspace 7.1.33\null }), the maps $\beta$ with $\beta(b)\leq\alpha(0)$ for a fixed $\alpha$ form the contractible simplex $\Delta^{\alpha(0)}$.
Forgetting $\beta$ therefore gives $\Stair(\const_{\Delta^{\op}}(\PastR{n}))\simeq\PastR{n}$, and $\Stair(\iota_{\mathrm{act}})$ is $\mathrm{act}$.

\emph{Step~3: the restricted zigzag commutes with $\mathrm{inc}$ and $\mathrm{act}$.}
The restriction maps $\mathrm{ev}_{k;(\alpha,\beta)}$ of \lk{construction.19.2.3}{Construction\nobreakspace 19.2.3\null } map $\CoreCh_k^{\mathrm{act}}$ into $\sNest_{a,b}^{\mathrm{act}}$.
They induce the composite
\begin{equations*}[rL]
  \abs{\CoreCh_\bullet^{\mathrm{act}}}
  &\xrightarrow{\;\pi_{\mathrm{Stair}}^{\mathrm{act}}\;}
  \Map_{\Fun(\Delta^{\op}\times\Delta_{\inj}^{\op},\Spa)}\bigl(\mathrm{St}_\bullet^{\mathrm{semi}},\,\abs{\sNest^{\mathrm{act}}}\bigr)\\
  &\xrightarrow[\;\simeq\;]{\;\abs{\mathrm{ext}}_*\;}
  \Map_{\Fun(\Delta^{\op}\times\Delta_{\inj}^{\op},\Spa)}\bigl(\mathrm{St}_\bullet^{\mathrm{semi}},\,\const_{\Delta_{\inj}^{\op}}(\PastR{n})\bigr).
\end{equations*}
By $(j_1)_!\dashv j_1^*$ (\lk{lemma.7.1.35}{Lemma\nobreakspace 7.1.35\null }) and Step~2, the target identifies with
\[
  \Stair(\const_{\Delta^{\op}}(\PastR{n}))|_{\Delta_{\inj}^{\op}}\simeq\PastR{n}|_{\Delta_{\inj}^{\op}}.
\]
Because $B_0\subseteq B_{\beta(0)}\subseteq B_{\beta(b)}$ for every $(\alpha,\beta)\in(\mathrm{St}_k^{\mathrm{semi}})_{a,b}$, applying $\mathrm{ext}$ to $\mathrm{ev}_{k;(\alpha,\beta)}(\mathbf B,E)$ recovers $(\id\times\abs{\alpha}\times\id)^*E$ (\lk{lemma.17.1.40}{Lemma\nobreakspace 17.1.40\null }, \lk{section*.2104}{Lemma\nobreakspace 17.1.39\null \nobreakspace\textup{{\textup  {(ii)}}\null }}).
Hence $\abs{\mathrm{ext}}_*\circ\pi_{\mathrm{Stair}}^{\mathrm{act}}$ coincides with $\abs{p_\bullet}$ under this identification and is an equivalence.
By Step~2, $\iota_{\mathrm{act}}\circ\abs{\mathrm{ext}}$ is the inclusion $\abs{\sNest^{\mathrm{act}}}\to\abs{\sNest}$, so we obtain a commutative diagram in $\Fun(\Delta_{\inj}^{\op},\Spa)$
\[
  \dg{181}{346.56418pt}{35.1957pt}{32.39948pt}
\]
whose top composite is the equivalence $\PastR{n}|_{\Delta_{\inj}^{\op}}\simeq\Stair(\const_{\Delta^{\op}}(\PastR{n}))|_{\Delta_{\inj}^{\op}}$ identified above.
Inverting both left arrows proves the lemma.
\end{proof}

\begin{definition}[Local $T_1$-constancy]
\label{def:emod-local-constancy}
Let $n\geq0$.
An escape family $W\in\Past^+(\FlagR{n}\times\DSt{1})$ is \emph{locally $T_1$-constant near $\{e_0\}$} if for every compact subset $K\subseteq\R^n$ there exists $\varepsilon\in(0,1]$ such that the component-refined restriction (\lk{definition.13.2.9}{Definition\nobreakspace 13.2.9\null }) satisfies
\[
  W|_{K\times\{T_1\leq\varepsilon\}}=(W|_{e_0})|_K\times\{T_1\leq\varepsilon\}
\]
as partitions, where $\{T_1\leq\varepsilon\}\subseteq\DSt{1}$ carries the two-stratum partition $\{\{e_0\},(0,\varepsilon]\}$.
\end{definition}

\begin{lemma}[Unions of path components in a complete Segal space]
\label{lem:emod-union-of-components}
Let $\mathcal C\in\Fun(\Delta^{\op},\Spa)$ be a complete Segal space.
\begin{enumerate}[label=\textup{(\roman*)}]
  \item\ilb{item:emod-union-of-components-classes}
    Every class of morphisms of $\mathcal C$ closed under equivalence in $\Fun(\Delta^1,\mathcal C)$ is a union of path components of $\mathcal C_1$.
    In particular, this holds for equivalences and for each class of an orthogonal factorization system on $\mathcal C$.
  \item\ilb{item:emod-union-of-components-slice}
    For every $Y\in\mathcal C_0$, two morphisms with target $Y$ joined by a path in $\mathcal C_1$ with constant target $Y$ are equivalent in $\mathcal C_{/Y}$.
\end{enumerate}
\end{lemma}
\begin{proof}[prf:emod-union-of-components]
The $n=1$ case of \lk{theorem.A.3.6}{Theorem\nobreakspace A.3.6\null } identifies $\mathcal C$ with the Segal nerve of an $\infty$-category $C$.
Its degree-one space is $\Fun(\Delta^1,C)^{\simeq}$, whose components are equivalence classes of arrows.
Equivalences are closed under equivalence of arrows by two-out-of-three.
Each class of an orthogonal factorization system is the orthogonal of the other (\lk{proposition.1.2.4}{Proposition\nobreakspace 1.2.4\null }).
It is closed under equivalence of arrows, because orthogonality is the condition that a square of mapping spaces is cartesian (\lk{lemma.1.2.10}{Lemma\nobreakspace 1.2.10\null }).
The fibre of the target map at $Y$ is $(C_{/Y})^{\simeq}$, so paths in that fibre give the equivalences in the second assertion.
\end{proof}

\begin{lemma}[Local $T_1$-constancy implies inertness]
\label{lem:emod-local-constancy}
Let $n\geq0$, and let $W\in\Past^+(\FlagR{n}\times\DSt{1})$ be locally $T_1$-constant near $\{e_0\}$ (\lk{definition.19.5.2}{Definition\nobreakspace 19.5.2\null }).
Then $(\pi_{\mathrm{Stair},1}\circ\pi_{\mathrm{Esc},1}^{-1})(W)\in\Stair(\NestR{n})_1$ is inert (\lk{construction.19.2.5}{Construction\nobreakspace 19.2.5\null }, \lk{definition.17.3.21}{Definition\nobreakspace 17.3.21\null }).
\end{lemma}
\begin{proof}[prf:emod-local-constancy]
We show that $W$ lies in the path component of $\pi_{\mathrm{Esc},1}(\mathbf B,W^{\mathrm{end}})$ for a core chain $(\mathbf B,W^{\mathrm{end}})\in(\CoreCh_1)_0$ (\lk{definition.19.2.1}{Definition\nobreakspace 19.2.1\null }) with $\pi_{\mathrm{Stair},1}(\mathbf B,W^{\mathrm{end}})$ inert.
For $n=0$, $\PastR[+]{0}_1\simeq\abs{\CoreCh_1}\simeq\Stair(\NestR{0})_1\simeq\ast$, so up to equivalence the only morphism of $\Stair(\NestR{0})$ is an identity, which is inert; assume $n\geq1$.

\emph{Step~1: a locally $T_1$-constant family $\widetilde W$ in the path component of $W$ with $\widetilde W|_{e_0}\in\Past(\FlagR{n})$.}
Since $W|_{e_0}$ is flag-compact (\lk{section*.1506}{Definition\nobreakspace 13.6.4\null \nobreakspace\textup{{\textup  {(1)}}\null }}), choose a PL flag homeomorphism $h\colon\R^n\xrightarrow{\cong}\R^n$ with $(h^{-1})^*(W|_{e_0})=Y_0\in\Past(\FlagR{n})$ having end radius $R_0>0$.
Set $\varphi=h^{-1}\in(\FlHomeo_n)_0$ (\lk{lemma.13.2.7}{Lemma\nobreakspace 13.2.7\null }) and $\widetilde W=(\varphi\times\id_{\DSt{1}})^*W\in\Past^+(\FlagR{n}\times\DSt{1})$ (\lk{lemma.18.1.15}{Lemma\nobreakspace 18.1.15\null }).
By \lk{lemma.18.4.6}{Lemma\nobreakspace 18.4.6\null }, $\widetilde W$ lies in the same path component of $\PastR[+]{n}_1$ as $W$, and by \lk{lemma.13.3.3}{Lemma\nobreakspace 13.3.3\null }\lk{section*.1381}{\textup{{\textup  {(i)}}\null }}, \lk{section*.1382}{\textup{{\textup  {(ii)}}\null }}, \lk{section*.1384}{\textup{{\textup  {(iv)}}\null }}, $\widetilde W|_{e_0}=\varphi^*(W|_{e_0})=Y_0$.
Because $\varphi$ preserves compact subsets, $\widetilde W$ remains locally $T_1$-constant near $\{e_0\}$: for every compact $K\subseteq\R^n$, picking $\varepsilon\in(0,1]$ for $\varphi(K)$ gives
\[
  \widetilde W|_{K\times\{T_1\leq\varepsilon\}}
  =(\varphi|_K\times\id_{\{T_1\leq\varepsilon\}})^*\bigl(W|_{\varphi(K)\times\{T_1\leq\varepsilon\}}\bigr)
  =(Y_0|_K)\times\{T_1\leq\varepsilon\}
\]
by \lk{lemma.13.3.3}{Lemma\nobreakspace 13.3.3\null }\lk{section*.1381}{\textup{{\textup  {(i)}}\null }}, \lk{section*.1382}{\textup{{\textup  {(ii)}}\null }}.

\emph{Step~2: a constant family on a collared box.}
Set $B_0=D_{R_0+2}$.
We construct a family $W^{(1)}$ in the path component of $W$ such that
\[
  W^{(1)}|_{B_0^{+2}\times\DSt{1}}
  =(Y_0|_{B_0^{+2}})\times\DSt{1}.
\]
By \lk{section*.2071}{Lemma\nobreakspace 17.1.14\null \nobreakspace\textup{{\textup  {(i)}}\null }}, $B_0$ is collared in $Y_0$ with collar width~$2$ and $Y_0=\operatorname{ext}(Y_0\|_{B_0})$.
For every $(J,\epsilon)\in\mathcal F_n$, the face collar $W_{J,2}^\epsilon(B_0)$ lies in $B_0^{+2}$.
Choose $\varepsilon_0\in(0,1)$ with $\widetilde W|_{B_0^{+2}\times\{T_1\leq\varepsilon_0\}}=(Y_0|_{B_0^{+2}})\times\{T_1\leq\varepsilon_0\}$.
Put $\lambda=(\varepsilon_0)=\lambda^{(0,\varepsilon_0)}$ (\lk{construction.13.5.14}{Construction\nobreakspace 13.5.14\null }), and pull $\widetilde W$ back along the coordinatewise rescaling homotopy $b_\lambda\colon\DSt{1}\times[0,1]\to\DSt{1}$, given by $T_1(b_{\lambda,s}(t))=\max\{\varepsilon_0 T_1(t),T_1(t)-s\}$ (\lk{section*.1495}{Lemma\nobreakspace 13.5.15\null \nobreakspace\textup{{\textup  {(i)}}\null }}, \lk{section*.2280}{Theorem\nobreakspace 18.4.2\null \nobreakspace\textup{{\textup  {(ii)}}\null }}); this joins $\widetilde W$ in $\PastR[+]{n}_1$ to $W^{(1)}=b_{\lambda,1}^*\widetilde W$.
Since $b_{\lambda,1}=e_\lambda$, given by $T_1(e_\lambda(t))=\varepsilon_0 T_1(t)$, maps $\DSt{1}$ homeomorphically onto $\{T_1\leq\varepsilon_0\}\subseteq\DSt{1}$ fixing $e_0$, the composition and commutation identities for component base change (\lk{section*.1381}{Lemma\nobreakspace 13.3.3\null \nobreakspace\textup{{\textup  {(i)}}\null }}, \lk{section*.1384}{Lemma\nobreakspace 13.3.3\null \nobreakspace\textup{{\textup  {(iv)}}\null }}) give $W^{(1)}|_{B_0^{+2}\times\DSt{1}}=(Y_0|_{B_0^{+2}})\times\DSt{1}$ and $W^{(1)}|_{e_0}=Y_0=\operatorname{ext}(Y_0\|_{B_0})$.

\emph{Step~3: a family $W^{\mathrm{end}}$ in the path component of $W$ with $W^{\mathrm{end}}|_{e_1}=\operatorname{ext}(W^{\mathrm{end}}\|_{B_1\times\{e_1\}})$.}
Applying \lk{lemma.19.1.15}{Lemma\nobreakspace 19.1.15\null } at $k=1$ and $P=\Delta^0$ to $W^{(1)}$ and $B_{\mathrm{in}}=B_0^{+2}$ yields a box $B_1$ with $B_0^{+2}\boxin B_1$ and two homotopies joining $W^{(1)}$ to $W^{\mathrm{end}}$ in $\PastR[+]{n}_1$.
By \lk{section*.2323}{Lemma\nobreakspace 19.1.15\null \nobreakspace\textup{{\textup  {(i)}}\null }} and \lk{section*.2325}{Lemma\nobreakspace 19.1.15\null \nobreakspace\textup{{\textup  {(iii)}}\null }}, both homotopies fix $B_0^{+2}\times\DSt{1}$ and $\R^n\times\{e_0\}$, the box $B_1$ is collared in $W^{\mathrm{end}}$ over $\{e_1\}$, and $W^{\mathrm{end}}|_{e_1}=\operatorname{ext}(W^{\mathrm{end}}\|_{B_1\times\{e_1\}})$.

\emph{Step~4: $((B_0\boxin B_1),W^{\mathrm{end}})$ is a core chain with inert image under $\pi_{\mathrm{Stair},1}$.}
Because both homotopies fix $B_0^{+2}\times\DSt{1}$ and $\{e_0\}$, we have $W^{\mathrm{end}}|_{B_0^{+2}\times\DSt{1}}=(Y_0|_{B_0^{+2}})\times\DSt{1}$ and $W^{\mathrm{end}}|_{e_0}=Y_0=\operatorname{ext}(Y_0\|_{B_0})$.
Hence $B_0$ is collared in $W^{\mathrm{end}}$ over $\DSt{1}$, so $(B_0,W^{\mathrm{end}}\|_{B_0\times\DSt{1}})=(B_0,(Y_0\|_{B_0})\times\DSt{1})\in(\sNest_{1,0})_0$ (\lk{section*.2089}{Lemma\nobreakspace 17.1.29\null \nobreakspace\textup{{\textup  {(ii)}}\null }}).
The boxes $B_0$ and $B_1$ are collared in the fibre $W^{\mathrm{end}}|_{e_1}$, a flagged-stratified family over $\DSt{0}$ (\lk{lemma.17.1.11}{Lemma\nobreakspace 17.1.11\null }, \lk{section*.1550}{Theorem\nobreakspace 13.9.1\null \nobreakspace\textup{{\textup  {(i)}}\null }}).
So $W^{\mathrm{end}}\|_{B_1\times\{e_1\}}$ is normal (\lk{section*.2064}{Lemma\nobreakspace 17.1.10\null \nobreakspace\textup{{\textup  {(i)}}\null }}) and $((B_0\boxin B_1),W^{\mathrm{end}}\|_{B_1\times\{e_1\}})\in(\sNest_{0,1})_0$ (\lk{section*.2089}{Lemma\nobreakspace 17.1.29\null \nobreakspace\textup{{\textup  {(ii)}}\null }}).
This verifies~\textup{(S-Box)}, \textup{(S-Col)}, and~\textup{(S-Esc)}.
Hence $((B_0\boxin B_1),W^{\mathrm{end}})\in(\CoreCh_1)_0$ (\lk{definition.19.2.1}{Definition\nobreakspace 19.2.1\null }), and its image under $\pi_{\mathrm{Esc},1}$ lies in the path component of $W$.

Put $V=((B_0\boxin B_1),W^{\mathrm{end}}\|_{B_1\times\{e_1\}})\in(\sNest_{0,1})_0$.
Evaluating $\mathrm{ev}_{1;(\alpha,\beta)}$ (\lk{construction.19.2.3}{Construction\nobreakspace 19.2.3\null }) on the generating cells $(\id_{[1]},(0))$ and $((1),\id_{[1]})$ of $\mathrm{St}_1^{\mathrm{semi}}$ (\lk{lemma.7.1.35}{Lemma\nobreakspace 7.1.35\null }) yields the constant active $1$-simplex $(B_0,(Y_0\|_{B_0})\times\DSt{1})$ on $d_1V=(B_0,Y_0\|_{B_0})$ and the pair $V$.
These are also the restrictions of $\iota_{\Inert}(V)$ to the two cells, so \lk{lemma.17.3.26}{Lemma\nobreakspace 17.3.26\null } gives
\[
  \pi_{\mathrm{Stair},1}\bigl((B_0\boxin B_1),W^{\mathrm{end}}\bigr)
  \simeq\iota_{\Inert}(V),
\]
which is inert in $\Stair(\NestR{n})$ (\lk{definition.17.3.21}{Definition\nobreakspace 17.3.21\null }).
Inert morphisms form a union of path components of the arrow space $\Stair(\NestR{n})_1$ of the complete Segal space $\Stair(\NestR{n})$ (\lk{section*.2365}{Lemma\nobreakspace 19.5.3\null \nobreakspace\textup{{\textup  {(i)}}\null }}, \lk{corollary.17.3.23}{Corollary\nobreakspace 17.3.23\null }).
The equivalence $\pi_{\mathrm{Stair},1}\circ\pi_{\mathrm{Esc},1}^{-1}\colon\PastR[+]{n}_1\xrightarrow{\simeq}\Stair(\NestR{n})_1$ (\lk{theorem.19.3.8}{Theorem\nobreakspace 19.3.8\null }, \lk{theorem.19.4.6}{Theorem\nobreakspace 19.4.6\null }) preserves path components, so it sends $W$ to an inert morphism.
\end{proof}

\begin{proposition}[Zooms fixing a collared box map to box zooms]
\label{prop:emod-box-zooms}
Let $n\geq1$, let $Y\in\Past(\FlagR{n})$, and let $B\boxin D$ be boxes collared in $Y$ (\lk{definition.17.1.6}{Definition\nobreakspace 17.1.6\null }) such that $Y_D=Y$.
Let $N\subseteq\operatorname{int}(D)$ be an open neighbourhood of $B$ containing a collar $W_{J,\eta}^\epsilon(B)$ of every face of $B$, let $e$ be an admissible PL flag chart of $Y$ (\lk{definition.18.3.1}{Definition\nobreakspace 18.3.1\null }) with $e^*Y=Y_B$ and $e|_N=\id_N$, and let $\varphi\in\mathcal Z_1(e)_0$ (\lk{definition.18.3.2}{Definition\nobreakspace 18.3.2\null }) satisfy $\varphi_{t,\bullet}|_N=\id_N$ for every $t\in(0,1]$.
Then:
\begin{enumerate}[label=\textup{(\roman*)}]
  \item\ilb{item:emod-box-zooms-core-chain}
    $((B\boxin D),\,Z(e,\varphi))$ is a $0$-simplex of $\CoreCh_1$ (\lk{definition.19.2.1}{Definition\nobreakspace 19.2.1\null }) whose image under $\pi_{\mathrm{Stair},1}\colon\abs{\CoreCh_1}\to\Stair(\NestR{n})_1$ (\lk{construction.19.2.5}{Construction\nobreakspace 19.2.5\null }) is the inert morphism $\iota_{\Inert}((B\boxin D),Y\|_D)$ (\lk{construction.7.1.33}{Construction\nobreakspace 7.1.33\null });
  \item\ilb{item:emod-box-zooms-box-zoom}
    when $D=D_M$ with $M\in I_{Y,B}$ (\lk{lemma.17.4.1}{Lemma\nobreakspace 17.4.1\null }), this inert morphism is the box zoom $\BZoom_{Y,B}\colon Y_B\inertto Y$ (\lk{definition.17.4.2}{Definition\nobreakspace 17.4.2\null }).
\end{enumerate}
\end{proposition}
\begin{proof}[prf:emod-box-zooms]
By \lk{lemma.18.3.10}{Lemma\nobreakspace 18.3.10\null }, $Z(e,\varphi)\in\Past^+(\FlagR{n}\times\DSt{1})$ has fibres $e^*Y=Y_B$ over $e_0$ and $Y=Y_D$ over $e_1$, verifying~\textup{(S-Esc)} at both $e_0$ and $e_1$.
Since $\Phi_\varphi(x,t)=(x,t)$ on $N\times\DSt{1}$, we have $Z(e,\varphi)|_{N\times\DSt{1}}=(Y|_N)\times\DSt{1}$, so $B$ is collared in $Z(e,\varphi)$ over $\DSt{1}$ (\lk{section*.2058}{Lemma\nobreakspace 17.1.7\null \nobreakspace\textup{{\textup  {(ii)}}\null }}), and $(B,Z(e,\varphi)\|_{B\times\DSt{1}})=(B,(Y\|_B)\times\DSt{1})\in(\sNest_{1,0})_0$.
Moreover, $Z(e,\varphi)\|_{D\times\{e_1\}}=Y\|_D$, and $((B\boxin D),Y\|_D)\in(\sNest_{0,1})_0$ because $B$ and $D$ are collared in $Y$.
Both memberships hold by \lk{section*.2089}{Lemma\nobreakspace 17.1.29\null \nobreakspace\textup{{\textup  {(ii)}}\null }}, verifying~\textup{(S-Box)} and~\textup{(S-Col)}.
Hence $((B\boxin D),Z(e,\varphi))\in(\CoreCh_1)_0$.
Evaluating $\mathrm{ev}_{1;(\alpha,\beta)}$ (\lk{construction.19.2.3}{Construction\nobreakspace 19.2.3\null }) on the generating cells $(\id_{[1]},(0))$ and $((1),\id_{[1]})$ of $\mathrm{St}_1^{\mathrm{semi}}$ (\lk{lemma.7.1.35}{Lemma\nobreakspace 7.1.35\null }) gives the degenerate simplex $(B,(Y\|_B)\times\DSt{1})$ and $((B\boxin D),Y\|_D)$.
These are also the restrictions of $\iota_{\Inert}((B\boxin D),Y\|_D)$ to the two cells, so $\pi_{\mathrm{Stair},1}((B\boxin D),Z(e,\varphi))\simeq\iota_{\Inert}((B\boxin D),Y\|_D)$ by \lk{lemma.17.3.26}{Lemma\nobreakspace 17.3.26\null }, proving~\lk{section*.2369}{\textup{{\textup  {(i)}}\null }}.
Clause~\lk{section*.2370}{\textup{{\textup  {(ii)}}\null }} then follows from \lk{definition.17.4.2}{Definition\nobreakspace 17.4.2\null }.
\end{proof}

\begin{construction}[Dyadic box charts]
\label{con:exit-box-chart}
Let $n\geq1$, let $B=\prod_{i=1}^n[a_i,b_i]\subseteq\R^n$ be a box (\lk{definition.17.1.1}{Definition\nobreakspace 17.1.1\null }), and let $\eta\in(0,1)$ be smaller than $\tfrac14$ of every side length $b_i-a_i$.
Set $B^-=B^{-\eta/2}$ and $N_B=B^{-\eta/8}$ (\lk{notation.17.1.2}{Notation\nobreakspace 17.1.2\null }).
For each $1\leq i\leq n$, take the interval chart $h_i$ of \lk{construction.19.1.2}{Construction\nobreakspace 19.1.2\null } with
\[
  (L_i,p_i,q_i,U_i)=(a_i,a_i+\tfrac\eta8,b_i-\tfrac\eta8,b_i).
\]
Take $\kappa=1+\eta/8$ and define $\chi_{B,\eta}(x)=(h_i(x_i))_{i=1}^n$.
For every $1\leq i\leq n$, define the \emph{displacement} $\bar\delta_{B,\eta,i}\colon\R\to[-\infty,\infty]$ by
\[
  \bar\delta_{B,\eta,i}(y)=
  \left\{\begin{equations*}[l'l][t]
    -\infty, & y\leq a_i,\\
    (\chi_{B,\eta})_i^{-1}(y)-y, & a_i<y<b_i,\\
    +\infty, & y\geq b_i.
  \end{equations*}\right.
\]
\end{construction}

\begin{lemma}[Dyadic box charts restrict collared diagrams]
\label{lem:exit-box-chart}
Let $n\geq1$, let $B=\prod_{i=1}^n[a_i,b_i]\subseteq\R^n$ be a box, and let $\eta\in(0,1)$ be smaller than $\tfrac14$ of every side length of $B$; keep the notation of \lk{construction.19.5.6}{Construction\nobreakspace 19.5.6\null }.
\begin{enumerate}[label=\textup{(\roman*)}]
  \item\ilb{item:exit-box-chart-monotonicity}
    The map $\chi_{B,\eta}\colon\R^n\xrightarrow{\cong}\operatorname{int}(B)$ is a PL flag isomorphism.
    For every $1\leq i\leq n$, every slope of $(\chi_{B,\eta})_i^{-1}$ is at least~$1$, and $\bar\delta_{B,\eta,i}\colon\R\to[-\infty,\infty]$ is nondecreasing and continuous, vanishes on $[a_i+\tfrac\eta8,b_i-\tfrac\eta8]$, and is finite on $(a_i,b_i)$.
  \item\ilb{item:exit-box-chart-pullback}
    If $B$ is collared in $Y\in\Past(\FlagR{n})$ with width $\eta$ (\lk{definition.17.1.6}{Definition\nobreakspace 17.1.6\null }), then $B^-$ is collared in $Y$ with width $\tfrac\eta2$, $\operatorname{int}(N_B)$ contains the two-sided collar of $B^-$ of width $\tfrac\eta4$, and
    \[
      \chi_{B,\eta}^*Y=\operatorname{ext}\bigl(Y\|_{B^-}\bigr)\in\Past(\FlagR{n})
    \]
    (\lk{definition.17.1.4}{Definition\nobreakspace 17.1.4\null }, \lk{construction.17.1.12}{Construction\nobreakspace 17.1.12\null }, \lk{section*.2072}{Lemma\nobreakspace 17.1.14\null \nobreakspace\textup{{\textup  {(ii)}}\null }}).
  \item\ilb{item:exit-box-chart-identity}
    If $B'=\prod_{i=1}^n[a'_i,b'_i]\boxin B$ satisfies $B'^{+\eta}\subseteq\operatorname{int}(B^{-\eta})$, then for every $1\leq i\leq n$ the function $\bar\delta_{B,\eta,i}$ vanishes on a neighbourhood of $[a'_i,b'_i]$, and $\chi_{B,\eta}|_{B'}=\id_{B'}$.
\end{enumerate}
\end{lemma}
\begin{proof}[prf:exit-box-chart]
\emph{Assertion~\lk{section*.2372}{\textup{{\textup  {(i)}}\null }}.}
For every $1\leq i\leq n$, both face widths in coordinate $i$ are $\eta/8$.
The slopes of $h_i$ are $1$ on the core and $\eta\,2^{-d-4}$ on the $d$th unit interval on either side, for $d\geq0$.
By \lk{section*.2289}{Lemma\nobreakspace 19.1.3\null \nobreakspace\textup{{\textup  {(i)}}\null }}, the product $\chi_{B,\eta}\colon\R^n\xrightarrow{\cong}\operatorname{int}(B)$ is a PL flag isomorphism (\lk{definition.13.2.3}{Definition\nobreakspace 13.2.3\null }).
Since $\eta<1$, \lk{section*.2291}{Lemma\nobreakspace 19.1.3\null \nobreakspace\textup{{\textup  {(iii)}}\null }} gives inverse slopes at least $1$ and the stated monotone extended displacement, which vanishes on $[a_i+\eta/8,b_i-\eta/8]$.

\emph{Assertion~\lk{section*.2373}{\textup{{\textup  {(ii)}}\null }}.}
By \lk{lemma.17.1.9}{Lemma\nobreakspace 17.1.9\null }, $B^-$ is collared in $Y$ with width $\eta/2$.
Its collar of width $\eta/4$ lies in $\operatorname{int}(N_B)$.
The chart $\chi_{B,\eta}$ is the identity on $N_B$, so the pullback agrees with $Y$ on this collar and on $\operatorname{int}(B^-)$.

Put $c=\clamp_{B^-}$.
On $\operatorname{int}(B)$, a fibre of $c$ is a product of intervals and points.
A segment in a varying coordinate lies in the corresponding face collar of $B$ since its coordinate lies in $(a_i,a_i+\eta)$ or $(b_i-\eta,b_i)$.
The remaining coordinates are interior to their intervals in $B$.
Each such segment lies in a single stratum.
Changing one coordinate at a time therefore shows that each fibre lies in a component of the restricted partition $Y|_{\operatorname{int}(B)}$.
Hence every member $S$ of $Y|_{\operatorname{int}(B)}$ satisfies $S=(c|_{\operatorname{int}(B)})^{-1}(c(S))$.
Since $c\circ\chi_{B,\eta}=c=c\circ c$ and $c(\R^n)=B^-\subseteq\operatorname{int}(B)$, we get $\chi_{B,\eta}^{-1}(S)=c^{-1}(c(S))=c^{-1}(S)$, and taking connected components (\lk{definition.13.2.9}{Definition\nobreakspace 13.2.9\null }) gives
\[
  \chi_{B,\eta}^*(Y|_{\operatorname{int}(B)})
  =c^*(Y|_{\operatorname{int}(B)}).
\]
The fibres of $c$ on $\R^n$ are connected, so the components of the preimages on the right are unions of these fibres.
Thus the pullback is clamp-invariant beyond $B^-$.
It has $B^-$ collared with width $\tfrac\eta4$ and restricts to $F=Y\|_{B^-}$, because $\chi_{B,\eta}$ is the identity on $N_B$.

The family $F$ is normal (\lk{section*.2064}{Lemma\nobreakspace 17.1.10\null \nobreakspace\textup{{\textup  {(i)}}\null }}).
Its continuation $\operatorname{ext}(F)$ is clamp-invariant beyond $B^-$ (\lk{section*.2103}{Lemma\nobreakspace 17.1.39\null \nobreakspace\textup{{\textup  {(i)}}\null }}), has $B^-$ collared (\lk{section*.2093}{Lemma\nobreakspace 17.1.33\null \nobreakspace\textup{{\textup  {(ii)}}\null }}), and also restricts to $F$ (\lk{section*.2068}{Lemma\nobreakspace 17.1.13\null \nobreakspace\textup{{\textup  {(i)}}\null }}).
Taking the smaller collar width, \lk{lemma.17.1.38}{Lemma\nobreakspace 17.1.38\null } shows that the two partitions agree, so
\[
  \chi_{B,\eta}^*Y=\operatorname{ext}(Y\|_{B^-})\in\Past(\FlagR{n}).
\]

\emph{Assertion~\lk{section*.2374}{\textup{{\textup  {(iii)}}\null }}.}
From $B'^{+\eta}\subseteq\operatorname{int}(B^{-\eta})$ we have $[a'_i-\eta,b'_i+\eta]\subseteq[a_i+\tfrac\eta8,b_i-\tfrac\eta8]$ for every $1\leq i\leq n$.
By~\lk{section*.2372}{\textup{{\textup  {(i)}}\null }}, $\bar\delta_{B,\eta,i}$ vanishes on $[a'_i-\eta,b'_i+\eta]$, and $\chi_{B,\eta}|_{B'}=\id_{B'}$.
\end{proof}

\begin{lemma}[Zooms along charts of a collared box correspond to box zooms]
\label{lem:emod-box-chart-zoom}
Let $n\geq1$, let $Y\in\Past(\FlagR{n})$, and let $B\subseteq\R^n$ be a box collared in $Y$ (\lk{definition.17.1.6}{Definition\nobreakspace 17.1.6\null }).
\begin{enumerate}[label=\textup{(\roman*)}]
  \item\ilb{item:emod-box-chart-zoom-existence}
    There exists a coordinatewise admissible PL flag chart $e_\flat$ of $Y$ (\lk{definition.18.3.1}{Definition\nobreakspace 18.3.1\null }) with image $e_\flat(\R^n)=\operatorname{int}(B)$.
  \item\ilb{item:emod-box-chart-zoom-identification}
    For every admissible PL flag chart $e$ of $Y$ with $e(\R^n)=\operatorname{int}(B)$ and every $\varphi\in\mathcal Z_1(e)_0$ (\lk{definition.18.3.2}{Definition\nobreakspace 18.3.2\null }), the morphism $(\pi_{\mathrm{Stair},1}\circ\pi_{\mathrm{Esc},1}^{-1})(Z(e,\varphi))$ is equivalent in $\Stair(\NestR{n})_{/Y}$ to the box zoom $\BZoom_{Y,B}\colon Y_B\inertto Y$ (\lk{definition.17.4.2}{Definition\nobreakspace 17.4.2\null }).
\end{enumerate}
\end{lemma}
\begin{proof}[prf:emod-box-chart-zoom]
Write $B=\prod_{i=1}^n[a_i,b_i]$.
Choose $M\in I_{Y,B}$ (\lk{lemma.17.4.1}{Lemma\nobreakspace 17.4.1\null }) and put $D=D_M$.
Thus $D$ is collared in $Y$ and $Y_D=Y$ (\lk{section*.2071}{Lemma\nobreakspace 17.1.14\null \nobreakspace\textup{{\textup  {(i)}}\null }}).
Choose $\eta\in(0,1)$ smaller than $\tfrac14\min_i(b_i-a_i)$ so that $B$ is collared in $Y$ with width $\eta$ and $B^{+\eta}\subseteq\operatorname{int}(D)$.
Use the dyadic box chart $e_\flat=\chi_{B,\eta}$ of \lk{construction.19.5.6}{Construction\nobreakspace 19.5.6\null }, with $B_-=B^{-\eta/2}$ and $N_0=B^{-\eta/8}$.

\emph{Assertion~\lk{section*.2376}{\textup{{\textup  {(i)}}\null }}.}
By \lk{section*.2372}{Lemma\nobreakspace 19.5.7\null \nobreakspace\textup{{\textup  {(i)}}\null }} and \lk{section*.2373}{Lemma\nobreakspace 19.5.7\null \nobreakspace\textup{{\textup  {(ii)}}\null }}, $e_\flat$ is a PL flag isomorphism onto $\operatorname{int}(B)$ and $e_\flat^*Y=\operatorname{ext}(Y\|_{B_-})\in\Past(\FlagR{n})$.
Thus $e_\flat$ is admissible.

\emph{Assertion~\lk{section*.2377}{\textup{{\textup  {(ii)}}\null }}.}
Let $\varphi_0=\Med_{e_\flat}\in\mathcal Z_1(e_\flat)_0$ be the median zoom of $e_\flat$ (\lk{construction.18.3.5}{Construction\nobreakspace 18.3.5\null }, \lk{lemma.18.3.6}{Lemma\nobreakspace 18.3.6\null }).
Take $N=\operatorname{int}(N_0)\subseteq\operatorname{int}(D)$, an open neighbourhood of $B_-$ containing its face collars of width $\tfrac\eta4$, on which $e_\flat$ and every $\varphi_{0,t,\bullet}$ equal $\id_N$ (\lk{lemma.18.3.6}{Lemma\nobreakspace 18.3.6\null }).
Applying \lk{proposition.19.5.5}{Proposition\nobreakspace 19.5.5\null } to $(B_-\boxin D,N,e_\flat,\varphi_0)$ identifies $(\pi_{\mathrm{Stair},1}\circ\pi_{\mathrm{Esc},1}^{-1})(Z(e_\flat,\varphi_0))$ with $\iota_{\Inert}((B_-\boxin D),Y\|_D)$.
For $u\in[0,1]$, put $B_u=B^{-(1-u)\eta/2}$; then $B_u\subseteq B\subseteq B_u^{+\eta/2}$, so $B_u$ is collared in $Y$ with width $\tfrac\eta2$ (\lk{lemma.17.1.9}{Lemma\nobreakspace 17.1.9\null }).
By \lk{section*.2089}{Lemma\nobreakspace 17.1.29\null \nobreakspace\textup{{\textup  {(ii)}}\null }}, $((B_u\boxin D)_u,(Y\times\Delta^1)\|_D)$ is a $1$-simplex of $\sNest_{0,1}$ with constant outer face $(D,Y\|_D)$, joining $\iota_{\Inert}((B_-\boxin D),Y\|_D)$ to $\BZoom_{Y,B}=\iota_{\Inert}((B\boxin D),Y\|_D)$ in $\Stair(\NestR{n})_1$ with constant target $Y$.

Now let $e$ be an admissible PL flag chart of $Y$ with $e(\R^n)=\operatorname{int}(B)$ and let $\varphi\in\mathcal Z_1(e)_0$.
Set $h=e_\flat^{-1}\circ e\in(\FlHomeo_n)_0$ (\lk{lemma.13.2.7}{Lemma\nobreakspace 13.2.7\null }), and let $u\mapsto H_u$ be its clamping path over $[0,1]_u$, satisfying $H_0=\id_{\R^n}$ and $H_u=h$ for every $u\in[\tfrac12,1]$ (\lk{construction.18.1.10}{Construction\nobreakspace 18.1.10\null }, \lk{lemma.18.1.11}{Lemma\nobreakspace 18.1.11\null }).
Put
\[
  \Omega'=\bigl(e(\R^n)\times\{e_0\}\times[0,1]_s\bigr)\cup\bigl(\R^n\times\Row_1^1\times[0,1]_s\bigr),
\]
and define the PL flag isomorphism $\Theta\colon\R^n\times\DSt{1}\times[0,1]_s\xrightarrow{\cong}\Omega'$ over $\DSt{1}\times[0,1]_s$ by
\[
  \Theta(x,t,s)=\bigl(\widetilde\varphi_0(H_{\min(s,1-t)}(x),t),\,t,\,s\bigr)
\]
(\lk{construction.18.3.3}{Construction\nobreakspace 18.3.3\null }).
Applying \lk{lemma.18.1.17}{Lemma\nobreakspace 18.1.17\null } with $U_0=e(\R^n)=\operatorname{int}(B)$ and $U_1=\R^n$ pulls $Y$ back along $\Theta$ to a path in $\PastR[+]{n}_1$.
At $t=1$, we have $H_0=\id_{\R^n}$ and $\varphi_{0,1,\bullet}=\id_{\R^n}$, so this path has constant target $Y$.
Its endpoint at $s=0$ is $Z(e_\flat,\varphi_0)$, and its endpoint at $s=1$ is $Z(e,\psi)$, where $\psi(x,t)=\varphi_0(H_{1-t}(x),t)$ defines a vertex $\psi\in\mathcal Z_1(e)_0$ (since $H_{1-t}=h$ for $t\in(0,\tfrac12]$).
Because $\mathcal Z_1(e)$ is contractible (\lk{section*.2273}{Lemma\nobreakspace 18.3.9\null \nobreakspace\textup{{\textup  {(ii)}}\null }}), \lk{section*.2276}{Lemma\nobreakspace 18.3.10\null \nobreakspace\textup{{\textup  {(ii)}}\null }} joins $Z(e,\psi)$ to $Z(e,\varphi)$ in $\PastR[+]{n}_1$ with constant target $Y$.

It remains to compare the targets.
Since $\pi_{\mathrm{Stair}}\circ\pi_{\mathrm{Esc}}^{-1}$ is a morphism on $\Delta_{\inj}^{\op}$, it maps the homotopy fibre of $d_0$ on $\PastR[+]{n}_1$ over $Y$ to the homotopy fibre of $d_0$ on $\Stair(\NestR{n})_1$ over the image of $Y$.
The core chain $((B_-\boxin D),Z(e_\flat,\varphi_0))$ has $d_0$-face $(D,Y)\in(\CoreCh_0)_0$, which projects to $Y$ and to $(D,Y\|_D)$.
Since $\operatorname{ext}(Y\|_D)=Y$, this identifies the image of $Y$ with $Y$ as in \lk{lemma.19.5.1}{Lemma\nobreakspace 19.5.1\null }.
Hence the image of the path from $Z(e_\flat,\varphi_0)$ to $Z(e,\varphi)$ and the path from $\iota_{\Inert}((B_-\boxin D),Y\|_D)$ to $\BZoom_{Y,B}$ join in the homotopy fibre over $Y$.
Therefore $(\pi_{\mathrm{Stair},1}\circ\pi_{\mathrm{Esc},1}^{-1})(Z(e,\varphi))$ is equivalent in $\Stair(\NestR{n})_{/Y}$ to $\BZoom_{Y,B}$ (\lk{section*.2366}{Lemma\nobreakspace 19.5.3\null \nobreakspace\textup{{\textup  {(ii)}}\null }}, \lk{corollary.17.3.23}{Corollary\nobreakspace 17.3.23\null }).
\end{proof}

\section{The Escape Comparison Theorem}\label{sec:emod-escape-comparison}

The zigzag of core chains, together with \lk{lemma.19.5.1}{Lemma\nobreakspace 19.5.1\null }, \lk{lemma.19.5.4}{Lemma\nobreakspace 19.5.4\null }, and \lk{lemma.19.5.8}{Lemma\nobreakspace 19.5.8\null }, proves the Escape Comparison Theorem.

\begin{theorem}[The Escape Comparison Theorem]
\label{thm:emod-escape-comparison}
For every $n\geq0$, the simplicial space $\PastR[+]{n}$ of escaping pasting diagrams (\lk{definition.18.4.3}{Definition\nobreakspace 18.4.3\null }) is a complete Segal space and admits an equivalence of complete Segal spaces
\[
  \PastR[+]{n}\xrightarrow{\;\simeq\;}\Stair(\NestR{n}),
\]
unique up to contractible choice among extensions of $\pi_{\mathrm{Stair}}\circ\pi_{\mathrm{Esc}}^{-1}$ on $\Delta_{\inj}^{\op}$ (\lk{construction.19.2.5}{Construction\nobreakspace 19.2.5\null }), that restricts to $\id_{\PastR{n}}$ on compact families (\lk{theorem.18.1.1}{Theorem\nobreakspace 18.1.1\null }, \lk{definition.17.3.21}{Definition\nobreakspace 17.3.21\null }) and restricts to equivalences on active and inert morphisms (\lk{definition.18.4.5}{Definition\nobreakspace 18.4.5\null }).
\end{theorem}
\needspace{4\baselineskip}
\begin{proof}[prf:emod-escape-comparison]
For $n=0$, every space is terminal; assume $n\geq1$.

\emph{Step~1: $\PastR[+]{n}$ is a complete Segal space equivalent to $\Stair(\NestR{n})$, matching compact families and active morphisms.}
By \lk{theorem.19.3.8}{Theorem\nobreakspace 19.3.8\null } and \lk{theorem.19.4.6}{Theorem\nobreakspace 19.4.6\null }, the zigzag of \lk{construction.19.2.5}{Construction\nobreakspace 19.2.5\null } consists of degreewise equivalences in $\Fun(\Delta_{\inj}^{\op},\Spa)$:
\[
  \PastR[+]{n}\big|_{\Delta_{\inj}^{\op}}
  \xleftarrow[\;\simeq\;]{\;\pi_{\mathrm{Esc}}\;}
  \abs{\CoreCh_\bullet}
  \xrightarrow[\;\simeq\;]{\;\pi_{\mathrm{Stair}}\;}
  \Stair(\NestR{n})\big|_{\Delta_{\inj}^{\op}}.
\]
Since $\Stair(\NestR{n})$ is a complete Segal space (\lk{corollary.17.3.23}{Corollary\nobreakspace 17.3.23\null }) and the maps $[1]\to[k]$ and $[0]\to[1]$ that define the Segal maps lie in $\Delta_{\inj}$, $\PastR[+]{n}$ is a Segal space whose restriction to $\Delta_{\inj}^{\op}$ is quasi-unital via $s_0$.
The equivalence $\pi_{\mathrm{Stair}}\circ\pi_{\mathrm{Esc}}^{-1}$ is quasi-unital by \lk{section*.1638}{Lemma\nobreakspace 14.2.6\null \nobreakspace\textup{{\textup  {(ii)}}\null }}.
Using the $n=1$ model of \lk{theorem.A.3.6}{Theorem\nobreakspace A.3.6\null } and the quasi-unital extension of \lk{section*.3096}{Proposition\nobreakspace A.4.2\null \nobreakspace\textup{{\textup  {(i)}}\null }}, it extends uniquely up to contractible choice to an equivalence $\Psi\colon\PastR[+]{n}\xrightarrow{\simeq}\Stair(\NestR{n})$ in $\Fun(\Delta^{\op},\Spa)$, so $\PastR[+]{n}$ is a complete Segal space.
By \lk{lemma.19.5.1}{Lemma\nobreakspace 19.5.1\null }, \lk{lemma.14.2.6}{Lemma\nobreakspace 14.2.6\null }\lk{section*.1637}{\textup{{\textup  {(i)}}\null }}--\lk{section*.1638}{\textup{{\textup  {(ii)}}\null }}, and \lk{section*.3096}{Proposition\nobreakspace A.4.2\null \nobreakspace\textup{{\textup  {(i)}}\null }}, the relation $\Psi\circ\mathrm{inc}\simeq\mathrm{act}$ lifts uniquely to $\Fun(\Delta^{\op},\Spa)$, so $\Psi$ restricts to $\id_{\PastR{n}}$ on compact families and restricts to an equivalence on active morphisms.

\emph{Step~2: $\Psi$ restricts to an equivalence on inert morphisms.}
Inert morphisms of $\Stair(\NestR{n})$ form a union of path components of $\Stair(\NestR{n})_1$ (\lk{section*.2365}{Lemma\nobreakspace 19.5.3\null \nobreakspace\textup{{\textup  {(i)}}\null }}, \lk{corollary.17.3.23}{Corollary\nobreakspace 17.3.23\null }).
Fix $Y\in\Past(\FlagR{n})$, an admissible PL flag chart $e$ of $Y$ (\lk{definition.18.3.1}{Definition\nobreakspace 18.3.1\null }), and $\varphi\in\mathcal Z_1(e)_0$ (\lk{definition.18.3.2}{Definition\nobreakspace 18.3.2\null }).
For every compact subset $K\subseteq\R^n$, \lk{section*.2265}{Definition\nobreakspace 18.3.2\null \nobreakspace\textup{{\textup  {(1)}}\null }} gives $\varepsilon\in(0,1]$ such that $\Phi_\varphi(x,t)=(e(x),t)$ on $K\times\{T_1\leq\varepsilon\}$; letting $j_\varepsilon\colon\{T_1\leq\varepsilon\}\hookrightarrow\DSt{1}$ be the inclusion, \lk{lemma.13.3.3}{Lemma\nobreakspace 13.3.3\null }\lk{section*.1381}{\textup{{\textup  {(i)}}\null }}--\lk{section*.1382}{\textup{{\textup  {(ii)}}\null }} gives
\[
  Z(e,\varphi)|_{K\times\{T_1\leq\varepsilon\}}
  =\bigl((e|_K)\times j_\varepsilon\bigr)^*(Y\times\DSt{1})
  =(e^*Y)|_K\times\{T_1\leq\varepsilon\}.
\]
Thus $Z(e,\varphi)$ is locally $T_1$-constant near $\{e_0\}$ (\lk{definition.19.5.2}{Definition\nobreakspace 19.5.2\null }), so $\Psi_1(Z(e,\varphi))\simeq(\pi_{\mathrm{Stair},1}\circ\pi_{\mathrm{Esc},1}^{-1})(Z(e,\varphi))$ is inert in $\Stair(\NestR{n})$ by \lk{lemma.19.5.4}{Lemma\nobreakspace 19.5.4\null }.
Since inert morphisms of $\PastR[+]{n}$ are the path components of $\PastR[+]{n}_1$ meeting a zoom (\lk{definition.18.4.5}{Definition\nobreakspace 18.4.5\null }, \lk{section*.2365}{Lemma\nobreakspace 19.5.3\null \nobreakspace\textup{{\textup  {(i)}}\null }}), $\Psi_1$ maps inert morphisms of $\PastR[+]{n}$ into inert morphisms of $\Stair(\NestR{n})$.
Conversely, by \lk{section*.2208}{Proposition\nobreakspace 17.4.3\null \nobreakspace\textup{{\textup  {(i)}}\null }} and \lk{section*.2365}{Lemma\nobreakspace 19.5.3\null \nobreakspace\textup{{\textup  {(i)}}\null }}, every inert morphism of $\Stair(\NestR{n})$ lies in the path component of a box zoom $\BZoom_{Y',B}$ for some $Y'\in\Past(\FlagR{n})$ and some box $B$ collared in $Y'$.
By \lk{lemma.19.5.8}{Lemma\nobreakspace 19.5.8\null } and \lk{section*.2273}{Lemma\nobreakspace 18.3.9\null \nobreakspace\textup{{\textup  {(ii)}}\null }}, there exist an admissible PL flag chart $e_\flat$ of $Y'$ onto $\operatorname{int}(B)$ and $\varphi\in\mathcal Z_1(e_\flat)_0$ such that $\Psi_1(Z(e_\flat,\varphi))$ is equivalent in $\Stair(\NestR{n})_{/Y'}$ to $\BZoom_{Y',B}$.
Hence $\Psi$ restricts to an equivalence on inert morphisms.
\end{proof}

\begin{proposition}[Zooms map to inert morphisms and box zooms]
\label{prop:emod-escape-zooms}
Let $n\geq1$, let $Y\in\PastR{n}_0$, let $e$ be an admissible PL flag chart of $Y$ (\lk{definition.18.3.1}{Definition\nobreakspace 18.3.1\null }), and let $\varphi\in\mathcal Z_1(e)_0$ (\lk{definition.18.3.2}{Definition\nobreakspace 18.3.2\null }).
\begin{enumerate}[label=\textup{(\roman*)}]
  \item\ilb{item:emod-escape-zooms-inert}
    The equivalence $\PastR[+]{n}\xrightarrow{\simeq}\Stair(\NestR{n})$ of \lk{theorem.19.6.1}{Theorem\nobreakspace 19.6.1\null } sends the zoom $Z(e,\varphi)$ (\lk{definition.18.4.4}{Definition\nobreakspace 18.4.4\null }) to an inert morphism $e^*Y\inertto Y$ of $\Stair(\NestR{n})$, independent of $\varphi\in\mathcal Z_1(e)$ up to contractible choice.
  \item\ilb{item:emod-escape-zooms-box}
    If $e(\R^n)=\operatorname{int}(B)$ for a box $B$ collared in $Y$ (\lk{definition.17.1.6}{Definition\nobreakspace 17.1.6\null }), then the image of $Z(e,\varphi)$ under \lk{theorem.19.6.1}{Theorem\nobreakspace 19.6.1\null } is equivalent in $\Stair(\NestR{n})_{/Y}$ to the box zoom $\BZoom_{Y,B}\colon Y_B\inertto Y$ (\lk{definition.17.4.2}{Definition\nobreakspace 17.4.2\null }).
\end{enumerate}
\end{proposition}
\begin{proof}[prf:emod-escape-zooms]
By \lk{section*.2273}{Lemma\nobreakspace 18.3.9\null \nobreakspace\textup{{\textup  {(ii)}}\null }} and \lk{section*.2276}{Lemma\nobreakspace 18.3.10\null \nobreakspace\textup{{\textup  {(ii)}}\null }}, $\mathcal Z_1(e)$ is a contractible Kan complex mapping simplicially via $\varphi\mapsto Z(e,\varphi)$ into morphisms from $e^*Y$ to $Y$ in $\PastR[+]{n}$.
By \lk{definition.18.4.5}{Definition\nobreakspace 18.4.5\null } and \lk{theorem.19.6.1}{Theorem\nobreakspace 19.6.1\null }, the image of $Z(e,\varphi)$ in $\Stair(\NestR{n})$ is inert and independent of $\varphi$ up to contractible choice, proving~\lk{section*.2380}{\textup{{\textup  {(i)}}\null }}.
Since the equivalence of \lk{theorem.19.6.1}{Theorem\nobreakspace 19.6.1\null } restricts on $\Delta_{\inj}^{\op}$ to $\pi_{\mathrm{Stair}}\circ\pi_{\mathrm{Esc}}^{-1}$, clause~\lk{section*.2381}{\textup{{\textup  {(ii)}}\null }} follows from \lk{section*.2377}{Lemma\nobreakspace 19.5.8\null \nobreakspace\textup{{\textup  {(ii)}}\null }}.
\end{proof}

\begin{corollary}[{Nested boxes as active--inert squares in $\PastR[+]{n}$}]
\label{cor:emod-active-inert-squares}
For every $n\geq1$, the equivalences of \lk{theorem.17.3.20}{Theorem\nobreakspace 17.3.20\null }, \lk{corollary.7.1.46}{Corollary\nobreakspace 7.1.46\null }, and \lk{theorem.19.6.1}{Theorem\nobreakspace 19.6.1\null } identify $\NestR{n}$ with the double Segal space $\operatorname{Sq}(\PastR[+]{n},\Act,\Inert)$ of active--inert squares in $\PastR[+]{n}$.
They match $\NestR{n}[1,0]$ with the space $\PastR{n}_1$ of compact pasting families and $\NestR{n}[0,1]$ with the space of inert arrows, each of which is equivalent as an arrow to a box zoom (\lk{definition.17.4.2}{Definition\nobreakspace 17.4.2\null }).
\end{corollary}
\begin{proof}[prf:emod-active-inert-squares]
Composing $\Xi_n\colon\NestR{n}\xrightarrow{\simeq}\Nest_n$ (\lk{theorem.17.3.20}{Theorem\nobreakspace 17.3.20\null }) with $\Nest_n\xrightarrow{\simeq}\operatorname{Sq}(\Mol_n^+,\Act,\Inert)$ (\lk{corollary.7.1.46}{Corollary\nobreakspace 7.1.46\null }) and the inverse of the active--inert equivalence $\PastR[+]{n}\xrightarrow{\simeq}\Stair(\NestR{n})\xrightarrow{\simeq}\Mol_n^+$ (\lk{theorem.19.6.1}{Theorem\nobreakspace 19.6.1\null }, \lk{corollary.17.3.23}{Corollary\nobreakspace 17.3.23\null }) yields $\NestR{n}\xrightarrow{\simeq}\operatorname{Sq}(\PastR[+]{n},\Act,\Inert)$.
By naturality of staircase recognition (\lk{proposition.A.2.3}{Proposition\nobreakspace A.2.3\null }), this is the recognition equivalence of $\Stair(\NestR{n})$ followed by the inverse of the equivalence of \lk{theorem.19.6.1}{Theorem\nobreakspace 19.6.1\null }.
Hence it identifies $\NestR{n}[1,0]$ with $\PastR{n}_1$ by outward continuation (\lk{corollary.17.3.22}{Corollary\nobreakspace 17.3.22\null }) and $\NestR{n}[0,1]$ with the space of inert arrows.
Each inert arrow is equivalent as an arrow to a box zoom by \lk{section*.2208}{Proposition\nobreakspace 17.4.3\null \nobreakspace\textup{{\textup  {(i)}}\null }}.
\end{proof}

\begin{corollary}[Compact and escaping diagrams have the same moduli]
\label{cor:emod-compact-escape-objects}
For every $n\geq0$, the inclusions $\PastR{n}_0\to\PastR[+]{n}_0$ and $\Past(\FlagR{n}\times\Delta^\bullet)\subseteq\Past^+(\FlagR{n}\times\Delta^\bullet)$ are equivalences, the second of Kan complexes.
\end{corollary}
\begin{proof}[prf:emod-compact-escape-objects]
For $n=0$, every space is terminal; assume $n\geq1$.
Let $\Psi\colon\PastR[+]{n}\xrightarrow{\simeq}\Stair(\NestR{n})$ be the equivalence of \lk{theorem.19.6.1}{Theorem\nobreakspace 19.6.1\null }.
Evaluating at $k=0$ gives $\Psi_0\circ\mathrm{inc}_0\simeq\id_{\PastR{n}_0}$ with $\Psi_0\colon\PastR[+]{n}_0\xrightarrow{\simeq}\Stair(\NestR{n})_0\simeq\PastR{n}_0$ an equivalence (\lk{corollary.17.3.22}{Corollary\nobreakspace 17.3.22\null }).
Thus $\mathrm{inc}_0\colon\PastR{n}_0\to\PastR[+]{n}_0$ is an equivalence.
It is the realization of the inclusion $\Past(\FlagR{n}\times\Delta^\bullet)\subseteq\Past^+(\FlagR{n}\times\Delta^\bullet)$ (\lk{definition.13.9.5}{Definition\nobreakspace 13.9.5\null }, \lk{theorem.18.1.1}{Theorem\nobreakspace 18.1.1\null }), which is therefore a weak equivalence.
Both sides are Kan complexes by \lk{corollary.13.11.22}{Corollary\nobreakspace 13.11.22\null } and \lk{section*.2279}{Theorem\nobreakspace 18.4.2\null \nobreakspace\textup{{\textup  {(i)}}\null }}.
\end{proof}

\begin{corollary}[Zooms along flag homeomorphisms are equivalences]
\label{cor:emod-flag-homeomorphism-zooms}
Let $n\geq1$, let $Y\in\PastR{n}_0$, let $g$ be a PL flag homeomorphism of $\R^n$ (\lk{definition.13.2.3}{Definition\nobreakspace 13.2.3\null }), let $G\in\mathcal Z_1(g)_0$ (\lk{definition.18.3.2}{Definition\nobreakspace 18.3.2\null }), and let $Z(g,G)$ be its zoom family (\lk{construction.18.3.3}{Construction\nobreakspace 18.3.3\null }).
Then $Z(g,G)$ represents an equivalence $g^*Y\xrightarrow{\simeq}Y$ in $\PastR[+]{n}$ that is both active and inert.
\end{corollary}
\begin{proof}[prf:emod-flag-homeomorphism-action]
The map $(x,t)\mapsto(\widetilde G(x,t),t)$ of \lk{construction.18.3.3}{Construction\nobreakspace 18.3.3\null } is a PL flag homeomorphism of $\R^n\times\DSt{1}$ over $\DSt{1}$ with flag-compact fibre pullbacks, so \lk{lemma.18.1.17}{Lemma\nobreakspace 18.1.17\null } (with $U_0=U_1=\R^n$) places $Z(g,G)\in\Past^+(\FlagR{n}\times\DSt{1})$ with fibres $g^*Y$ over $e_0$ and $Y$ over $e_1$ (agreeing with \lk{definition.18.4.4}{Definition\nobreakspace 18.4.4\null } whenever $g^*Y\in\Past(\FlagR{n})$).
Pulling $Y$ back along $\Phi(x,t,s)=(\widetilde G(x,\min(s,t)),t,s)$ (\lk{lemma.18.1.17}{Lemma\nobreakspace 18.1.17\null }) gives a path in $\PastR[+]{n}_1$ from $s_0(g^*Y)$ to $Z(g,G)$.
Because $\PastR[+]{n}$ is a complete Segal space (\lk{theorem.19.6.1}{Theorem\nobreakspace 19.6.1\null }), equivalences form a union of path components of $\PastR[+]{n}_1$ (\lk{section*.2365}{Lemma\nobreakspace 19.5.3\null \nobreakspace\textup{{\textup  {(i)}}\null }}).
Hence $Z(g,G)$ is an equivalence in $\PastR[+]{n}$, and therefore both active and inert (\lk{theorem.7.1.41}{Theorem\nobreakspace 7.1.41\null }, \lk{corollary.17.3.23}{Corollary\nobreakspace 17.3.23\null }, \lk{theorem.19.6.1}{Theorem\nobreakspace 19.6.1\null }).
\end{proof}

\section{The Escape Moduli Theorem}\label{sec:emod-main-theorem}

Composing the Escape Comparison equivalence with the staircase of the Nested Box Theorem gives the Escape Moduli equivalence.

\begin{construction}[The Escape Moduli map]
\label{con:emod-mol}
Let $n\geq1$.
Define $\mol$ as the composite of the equivalence of \lk{theorem.19.6.1}{Theorem\nobreakspace 19.6.1\null } with $\Stair(\Xi_n)$ (\lk{corollary.17.3.23}{Corollary\nobreakspace 17.3.23\null }),
\[
  \mol\colon\PastR[+]{n}
  \xrightarrow{\;\simeq\;}
  \Stair(\NestR{n})
  \xrightarrow[\;\simeq\;]{\;\Stair(\Xi_n)\;}
  \Stair(\Nest_n)=\Mol_n^+.
\]
For $n=0$, let $\mol$ be the equivalence between the terminal simplicial spaces $\PastR[+]{0}\simeq\{\bullet\}\simeq\Mol_0^+$.
\end{construction}

\begin{theorem}[The Escape Moduli Theorem]
\label{thm:emod-escape-moduli}
Let $n\geq0$.
The active and inert morphisms of $\PastR[+]{n}$ (\lk{definition.18.4.5}{Definition\nobreakspace 18.4.5\null }) form an orthogonal factorization system $(\Act,\Inert)$.
The map from escaping pasting diagrams to molecules (\lk{theorem.18.4.2}{Theorem\nobreakspace 18.4.2\null }, \lk{theorem.7.1.41}{Theorem\nobreakspace 7.1.41\null }, \lk{construction.19.7.1}{Construction\nobreakspace 19.7.1\null })
\[
  \mol\colon\PastR[+]{n}\xrightarrow{\;\simeq\;}\Mol_n^+
\]
is an equivalence of complete Segal spaces whose active and inert restrictions are the equivalences
\begin{equations*}[rL]
  (\PastR[+]{n})^{\Act}
    &\simeq\PastR{n}\xrightarrow[\;\simeq\;]{\;\mol\;}\Mol_n
      \simeq(\Mol_n^+)^{\Act},\\
  (\PastR[+]{n})^{\Inert}
    &\xrightarrow{\;\simeq\;}(\Mol_n^+)^{\Inert},
\end{equations*}
where the middle active equivalence is the Compact Moduli equivalence (\lk{theorem.15.4.2}{Theorem\nobreakspace 15.4.2\null }).
\end{theorem}
\begin{proof}[prf:emod-escape-moduli]
For $n=0$, every level of $\PastR[+]{0}\simeq\PastR{0}\simeq\{\bullet\}\simeq\Mol_0\simeq\Mol_0^+$ is terminal; assume $n\geq1$.
By \lk{theorem.19.6.1}{Theorem\nobreakspace 19.6.1\null }, $\PastR[+]{n}$ is a complete Segal space, and both factors of $\mol$ (\lk{construction.19.7.1}{Construction\nobreakspace 19.7.1\null }) are equivalences of complete Segal spaces restricting to equivalences on active and inert morphisms (\lk{theorem.19.6.1}{Theorem\nobreakspace 19.6.1\null }, \lk{corollary.17.3.23}{Corollary\nobreakspace 17.3.23\null }).
On active parts, the first factor restricts to $\id_{\PastR{n}}$ (\lk{theorem.19.6.1}{Theorem\nobreakspace 19.6.1\null }) and $\Stair(\Xi_n)$ restricts to the Compact Moduli equivalence (\lk{theorem.17.3.20}{Theorem\nobreakspace 17.3.20\null }, \lk{theorem.15.4.2}{Theorem\nobreakspace 15.4.2\null }).
Hence \lk{theorem.7.1.41}{Theorem\nobreakspace 7.1.41\null } transports the orthogonal factorization system $(\Act,\Inert)$ from $\Mol_n^+$ to $\PastR[+]{n}$.
\end{proof}

\begin{corollary}[Occurrences in an escaping diagram]
\label{cor:emod-occurrences}
For every $n\geq0$ and every $Y\in\PastR{n}_0$,
\[
  \bigl((\PastR[+]{n})^{\Inert}_{/Y}\bigr)^{\simeq}
  \;\simeq\;
  \Map_{\PastR[+]{n}}\bigl(\GlobeR{n}{n},\,Y\bigr)
  \;\simeq\;
  \Occ(\mol Y).
\]
\end{corollary}
\begin{proof}[prf:emod-occurrences]
For $n=0$, every space is terminal; assume $n\geq1$.
By \lk{proposition.16.1.12}{Proposition\nobreakspace 16.1.12\null }, $\mol(\GlobeR{n}{n})\simeq c_n$.
Hence the equivalence $\mol$ of \lk{theorem.19.7.2}{Theorem\nobreakspace 19.7.2\null }, which matches inert morphisms, transports the occurrence equivalences of \lk{theorem.7.1.41}{Theorem\nobreakspace 7.1.41\null } and \lk{proposition.7.1.42}{Proposition\nobreakspace 7.1.42\null } to $\PastR[+]{n}$.
\end{proof}

\section{The Cut Lemma}\label{sec:emod-cut-lemma}

A strong transverse cut splits a compact pasting diagram along a hyperplane $\{x_{i+1}=c\}$ into two half-space diagrams.
The Cut Lemma identifies the resulting cocone with a binary composite in $\Mol_n^+$ (\lk{lemma.19.8.9}{Lemma\nobreakspace 19.8.9\null }).

\begin{definition}[Strong transverse cuts]
\label{def:emod-cut}
Let $n\geq1$, $0\leq i<n$, and $Y\in\Past(\FlagR{n})$.
A \emph{strong transverse cut} of $Y$ in direction $x_{i+1}$ is a pair $(c,\varepsilon)$ with $c\in\R$ and $\varepsilon>0$ such that on the open slab $S=\{x\in\R^n:\abs{x_{i+1}-c}<\varepsilon\}$, $Y$ is invariant under translation in $x_{i+1}$.
\end{definition}

\begin{construction}[The boxes of a cut]
\label{con:emod-cut-boxes}
Let $(c,\varepsilon)$ be a strong transverse cut of $Y\in\Past(\FlagR{n})$ in direction $x_{i+1}$ (\lk{definition.19.8.1}{Definition\nobreakspace 19.8.1\null }), let $R>0$ be an end radius of $Y$ (\lk{definition.13.6.2}{Definition\nobreakspace 13.6.2\null }), and fix $M>\max\{R,\,\abs{c}+\varepsilon\}+2$.
Define the closed boxes $B_0$, $B_-$, $B_+$, and $D=D_M=[-M,M]^n$ (written $B_0(M,\varepsilon)$ and $B_\pm(M,\varepsilon)$ when varying $M$ or $\varepsilon$) by their intervals:
\begin{enumerate}[label=\textup{(\arabic*)}]
  \item\ilb{item:emod-cut-boxes-box-coordinates-transverse-direction}
    in every coordinate $j\neq i+1$, $B_0$ has interval $[-(M-2),M-2]$, $B_\pm$ have interval $[-(M-1),M-1]$, and $D$ has interval $[-M,M]$;
  \item\ilb{item:emod-cut-boxes-box-intervals-direction}
    in coordinate $i+1$, $B_0$ has interval $[c-\tfrac\varepsilon4,c+\tfrac\varepsilon4]$, $B_-$ has interval $[-(M-1),c+\tfrac\varepsilon2]$, $B_+$ has interval $[c-\tfrac\varepsilon2,M-1]$, and $D$ has interval $[-M,M]$.
\end{enumerate}
\end{construction}

\begin{lemma}[Cut boxes are collared in families admitting a uniform cut]
\label{lem:emod-cut-boxes-collared}
Let $n\geq1$, $0\leq i<n$, and $k,p\geq0$, let $H\in\Past(\FlagR{n}\times\DSt{k}\times\Delta^p)$ have end radius $R>0$ (\lk{definition.13.6.2}{Definition\nobreakspace 13.6.2\null }), and suppose $(c,\varepsilon)$ is a strong transverse cut of $H|_{(t,q)}$ in direction $x_{i+1}$ for every $(t,q)\in\DSt{k}\times\Delta^p$ (\lk{definition.19.8.1}{Definition\nobreakspace 19.8.1\null }).
Set $I_{R,c,\varepsilon}=(\max\{R,\abs{c}+\varepsilon\}+2,\infty)$.
\begin{enumerate}[label=\textup{(\roman*)}]
  \item\ilb{item:emod-cut-boxes-collared-moving}
    For all PL functions $M\colon\Delta^p\to I_{R,c,\varepsilon}$ and $\varepsilon'\colon\Delta^p\to(0,\varepsilon]$, the moving boxes $B_0(M,\varepsilon')\boxin B_\pm(M,\varepsilon')\boxin D_M$ (\lk{construction.19.8.2}{Construction\nobreakspace 19.8.2\null }) are fibrewise collared in $H$ with uniform width
    \[
      \eta_0=\min_{q\in\Delta^p}\min\bigl\{M(q)-2-R,\,\tfrac14\varepsilon'(q)\bigr\}>0
    \]
    (\lk{definition.17.1.17}{Definition\nobreakspace 17.1.17\null }), giving two $p$-simplices
    \[
      \bigl((B_0(M,\varepsilon')\boxin B_\pm(M,\varepsilon')\boxin D_M),\,H\|_{D_M}\bigr)\in(\sNest_{k,2})_p
    \]
    sharing their $d_1$-face $((B_0(M,\varepsilon')\boxin D_M),\,H\|_{D_M})$, with $\operatorname{ext}(H\|_{D_M})=H$.
  \item\ilb{item:emod-cut-boxes-collared-constant-vertices}
    Let $k=0$ and $H=Y\times\Delta^p$ with $Y\in\Past(\FlagR{n})$, and let $B$ be one of $B_0$, $B_-$, $B_+$.
    The continuation $Y_B=\operatorname{ext}(Y\|_{B(M,\varepsilon')})$ is the same for all constants $(M,\varepsilon')\in I_{R,c,\varepsilon}\times(0,\varepsilon]$, and for all $M$ and $\varepsilon'$ as in~\lk{section*.2390}{\textup{{\textup  {(i)}}\null }},
    \[
      \operatorname{ext}\bigl((Y\times\Delta^p)\|_{B(M,\varepsilon')}\bigr)=Y_B\times\Delta^p.
    \]
\end{enumerate}
\end{lemma}
\begin{proof}[prf:emod-cut-boxes-collared]
\emph{Assertion~\lk{section*.2390}{\textup{{\textup  {(i)}}\null }}.}
Since $\abs{c}+\varepsilon'(q)\leq\abs{c}+\varepsilon<M(q)-2$ for every $q\in\Delta^p$, we have strict nesting $B_0(M(q),\varepsilon'(q))\boxin B_\pm(M(q),\varepsilon'(q))\boxin D_{M(q)}$, and compactness of $\Delta^p$ gives $\eta_0>0$.
Fix $(t,q)\in\DSt{k}\times\Delta^p$, a face $(J,\epsilon)\in\cF_n$ of one of $B_0(M(q),\varepsilon'(q))$, $B_\pm(M(q),\varepsilon'(q))$, or $D_{M(q)}$ with endpoints $b_\ell^\pm$, and $j\in J$, and put $W=W_{J,\eta_0}^\epsilon$ (\lk{definition.17.1.4}{Definition\nobreakspace 17.1.4\null }).
\begin{enumerate}[label=\textup{(\arabic*)}]
  \item If $b_j^{\epsilon_j}=\epsilon_j(M(q)-r)$ for some $r\in\{0,1,2\}$, then $\epsilon_jx_j>M(q)-2-\eta_0\geq R$ on $W$, where $H$ is invariant under translation in $x_j$ (\lk{definition.13.6.2}{Definition\nobreakspace 13.6.2\null }).
  \item Otherwise $j=i+1$ and $\abs{b_j^{\epsilon_j}-c}\leq\tfrac12\varepsilon'(q)$, so $\abs{x_{i+1}-c}<\tfrac34\varepsilon'(q)<\varepsilon$ on $W$, where $H|_{(t,q)}$ is invariant under translation in $x_{i+1}$ (\lk{definition.19.8.1}{Definition\nobreakspace 19.8.1\null }).
\end{enumerate}
In both cases every segment in direction $x_j$ inside $W\times\{(t,q)\}$ lies in one stratum of $H$.
Hence the four moving boxes are fibrewise collared in $H$ with width $\eta_0$ (\lk{section*.2057}{Lemma\nobreakspace 17.1.7\null \nobreakspace\textup{{\textup  {(i)}}\null }}, \lk{definition.17.1.17}{Definition\nobreakspace 17.1.17\null }), yielding the two $p$-simplices in $(\sNest_{k,2})_p$ sharing their $d_1$-face (\lk{section*.2089}{Lemma\nobreakspace 17.1.29\null \nobreakspace\textup{{\textup  {(ii)}}\null }}).
Since $M(q)>R$ for every $q\in\Delta^p$, both $H$ and $\operatorname{ext}(H\|_{D_M})$ are clamp-invariant beyond $D_M$ (\lk{section*.2099}{Lemma\nobreakspace 17.1.37\null \nobreakspace\textup{{\textup  {(i)}}\null }}, \lk{section*.2103}{Lemma\nobreakspace 17.1.39\null \nobreakspace\textup{{\textup  {(i)}}\null }}), have $D_M$ fibrewise collared with a common width (\lk{section*.2093}{Lemma\nobreakspace 17.1.33\null \nobreakspace\textup{{\textup  {(ii)}}\null }}), and share the restriction $H\|_{D_M}$; thus $\operatorname{ext}(H\|_{D_M})=H$ (\lk{lemma.17.1.38}{Lemma\nobreakspace 17.1.38\null }).

\emph{Assertion~\lk{section*.2391}{\textup{{\textup  {(ii)}}\null }}.}
Put $V=\operatorname{ext}(H\|_{B(M,\varepsilon')})$.
Choose constants $M_*\in I_{R,c,\varepsilon}$ and $\varepsilon_*>0$ with $M_*<M(q)$ and $\varepsilon_*<\varepsilon'(q)$ for every $q\in\Delta^p$, and put $C=B(M_*,\varepsilon_*)$.
Then $C\boxin B(M(q),\varepsilon'(q))$ for every $q$, and $V'=\operatorname{ext}(H\|_C)$ is $\operatorname{ext}(Y\|_C)\times\Delta^p$ (\lk{lemma.17.1.40}{Lemma\nobreakspace 17.1.40\null }).
We claim that $V=V'$.
This proves both statements, because $(M_*,\varepsilon_*)$ can be chosen below two given pairs.

We apply \lk{lemma.17.1.38}{Lemma\nobreakspace 17.1.38\null } to the constant box $C$.
By \lk{construction.17.1.32}{Construction\nobreakspace 17.1.32\null }, $V$ agrees with $H$ on the interior of $B(M,\varepsilon')$, and $V'$ agrees with $H$ on the interior of $C$.
Hence $V$ and $V'$ agree on the interior of $C$, and $C$ is fibrewise collared in $V$ by~\lk{section*.2390}{\textup{{\textup  {(i)}}\null }} for $(M_*,\varepsilon_*)$.
The partition $V'$ is clamp-invariant beyond $C$ and has $C$ fibrewise collared (\lk{section*.2103}{Lemma\nobreakspace 17.1.39\null \nobreakspace\textup{{\textup  {(i)}}\null }}, \lk{section*.2093}{Lemma\nobreakspace 17.1.33\null \nobreakspace\textup{{\textup  {(ii)}}\null }}).
It remains to prove that $V$ is clamp-invariant beyond $C$.

Let $\delta_0$ be the width of \lk{section*.2092}{Lemma\nobreakspace 17.1.33\null \nobreakspace\textup{{\textup  {(i)}}\null }} for $V$, and choose $h\in(0,\delta_0)$ smaller than the distances between corresponding endpoints of $C$ and $B(M(q),\varepsilon'(q))$ for every $q$.
Let $(x,q)\in\R^n\times\Delta^p$.
We clamp $x$ to $C$ one coordinate at a time, in two rounds.
\begin{enumerate}[label=\textup{(\arabic*)}]
  \item First clamp $x$ to $B(M(q),\varepsilon'(q))^{-h}$.
    Every segment lies in a half-space on which $V$ is invariant under translation in the moving coordinate, hence in one member of $V$.
  \item Then clamp the result to $C$, which gives $\clamp_C(x)$.
    A segment towards an endpoint $\pm(M_*-r)$ of $C$, with $r\in\{1,2\}$, lies in $\{\pm x_j>R\}$, and a segment towards an endpoint in the cut slab stays in the cut slab.
    Thus each segment lies in one member of $H$.
    It also lies in the interior of $B(M(q),\varepsilon'(q))$, where $V$ agrees with $H$, hence in one member of $V$.
\end{enumerate}
Therefore $(x,q)$ and $(\clamp_C(x),q)$ lie in one member of $V$.
\end{proof}

\begin{lemma}[The boxes of a cut give a square of box zooms]
\label{lem:emod-cut-square}
For a compact pasting diagram $Y\in\Past(\FlagR{n})$ with strong transverse cut $(c,\varepsilon)$ and cut boxes $B_0\boxin B_\pm\boxin D$ as in \lk{construction.19.8.2}{Construction\nobreakspace 19.8.2\null }, the two triples $((B_0\boxin B_\pm\boxin D),\,Y\|_D)\in(\sNest_{0,2})_0$ of \lk{lemma.19.8.3}{Lemma\nobreakspace 19.8.3\null } sharing their $d_1$-face $((B_0\boxin D),\,Y\|_D)$ determine a commutative square of box zooms in $\PastR[+]{n}$,
\[
  \dg{182}{84.64691pt}{29.19418pt}{29.19418pt}
\]
As $M$ varies in $I_{R,c,\varepsilon}$ and the width parameter varies in $(0,\varepsilon]$, these squares form a family with fixed vertices over a contractible space.
Each arrow is equivalent over its target to a zoom along an admissible coordinatewise PL flag chart.
\end{lemma}
\begin{proof}[prf:emod-cut-square]
Set $J=I_{R,c,\varepsilon}\times(0,\varepsilon]\subseteq\R^2$, a nonempty convex subset, so the simplicial set $\mathcal P(J)$ of PL maps $\Delta^p\to\R^2$ with image in $J$ is a contractible Kan complex (\lk{lemma.12.1.6}{Lemma\nobreakspace 12.1.6\null }).
By \lk{section*.2390}{Lemma\nobreakspace 19.8.3\null \nobreakspace\textup{{\textup  {(i)}}\null }} applied to $Y\times\Delta^p$, assigning to every $(M,\varepsilon')\in\mathcal P(J)_p$ the two $p$-simplices
\[
  \bigl((B_0(M,\varepsilon')\boxin B_\pm(M,\varepsilon')\boxin D_M),\,(Y\times\Delta^p)\|_{D_M}\bigr)\in(\sNest_{0,2})_p
\]
defines two simplicial maps $\mathcal P(J)\to\sNest_{0,2}$ sharing their $d_1$-face into $\sNest_{0,1}$.
By \lk{lemma.19.8.3}{Lemma\nobreakspace 19.8.3\null }, $\mathrm{ext}_0$ sends their vertices over the $p$-simplex $(M,\varepsilon')$ to the constant families $Y_{B_0}\times\Delta^p$, $Y_{B_\pm}\times\Delta^p$, and $Y\times\Delta^p$.

By \lk{corollary.19.6.3}{Corollary\nobreakspace 19.6.3\null }, the two maps realize to families of triangles of inert arrows in $\PastR[+]{n}$ over $\abs{\mathcal P(J)}$ with these fixed vertices and a common long edge.
Since $[1]\times[1]$ is the union of two copies of $[2]$ along their long edge, the triangles glue to the displayed squares.

We identify the arrows at a point $(M,\varepsilon')\in J$.
The arrows into $Y$ and the long edge are $\BZoom_{Y,B_\pm}$ and $\BZoom_{Y,B_0}$ by \lk{definition.17.4.2}{Definition\nobreakspace 17.4.2\null }.
The remaining arrows are represented by $((B_0\boxin B_\pm),Y\|_{B_\pm})$.
By \lk{section*.2209}{Proposition\nobreakspace 17.4.3\null \nobreakspace\textup{{\textup  {(ii)}}\null }}, $B_0$ is collared in $Y_{B_\pm}$, and $Y_{B_\pm}\|_{B_\pm}=Y\|_{B_\pm}$.
Enlarging $B_\pm$ to a cube joins this pair to a representative of $\BZoom_{Y_{B_\pm},B_0}$ with fixed source and target (\lk{lemma.17.1.49}{Lemma\nobreakspace 17.1.49\null }, \lk{section*.2104}{Lemma\nobreakspace 17.1.39\null \nobreakspace\textup{{\textup  {(ii)}}\null }}).
Finally, each of these box zooms is equivalent over its target to a zoom along an admissible coordinatewise PL flag chart by \lk{section*.2376}{Lemma\nobreakspace 19.5.8\null \nobreakspace\textup{{\textup  {(i)}}\null }}, \lk{section*.2273}{Lemma\nobreakspace 18.3.9\null \nobreakspace\textup{{\textup  {(ii)}}\null }}, and \lk{section*.2381}{Proposition\nobreakspace 19.6.2\null \nobreakspace\textup{{\textup  {(ii)}}\null }}.
\end{proof}

\begin{definition}[Cut cocones]
\label{def:emod-cut-cocone}
Let $(c,\varepsilon)$ be a strong transverse cut of $Y\in\Past(\FlagR{n})$ in direction $x_{i+1}$, with boxes $B_0\boxin B_\pm\boxin D$ (\lk{construction.19.8.2}{Construction\nobreakspace 19.8.2\null }).
Write $Y_0=Y_{B_0}$ (the \emph{slab diagram}) and $Y_\pm=Y_{B_\pm}$ (the \emph{lower} and \emph{upper half-space diagrams}); these do not depend on the choice of $M$ (\lk{section*.2391}{Lemma\nobreakspace 19.8.3\null \nobreakspace\textup{{\textup  {(ii)}}\null }}).
The \emph{cut cocone} $\mathcal C(Y,c,\varepsilon)$ of $(Y,c,\varepsilon)$ is the commutative square of box zooms of \lk{lemma.19.8.4}{Lemma\nobreakspace 19.8.4\null } with vertices $Y_0$, $Y_-$, $Y_+$, and $Y$.
\end{definition}

\begin{lemma}[Active families preserving collared boxes give active--inert squares]
\label{lem:emod-zoom-squares}
Let $n\geq1$, and let $H\in\Past(\FlagR{n}\times\DSt{1})$ be a compact pasting family from $X=H|_{e_0}$ to $Y=H|_{e_1}$ with end radius $R>0$ (\lk{definition.13.6.2}{Definition\nobreakspace 13.6.2\null }).
\begin{enumerate}[label=\textup{(\roman*)}]
  \item\ilb{item:emod-zoom-squares-square-compact-pasting-family}
    Let $B\subseteq\R^n$ be a box collared in $H$ over $\DSt{1}$ (\lk{definition.17.1.6}{Definition\nobreakspace 17.1.6\null }), and choose $M>R+2$ with $B\boxin D=D_M$.
    Then $((B\boxin D),\,H\|_D)\in(\sNest_{1,1})_0$ defines a commutative active--inert square in $\PastR[+]{n}$,
    \[
      \dg{183}{125.07559pt}{32.34218pt}{30.87608pt}
    \]
    where $H_B=\operatorname{ext}(H\|_B)\in\Past(\FlagR{n}\times\DSt{1})$.
  \item\ilb{item:emod-zoom-squares-compatible-across-strong-cut}
    Suppose $(c,\varepsilon)$ is a strong transverse cut of $H|_t$ in direction $x_{i+1}$ for every $t\in\DSt{1}$, and take $M>\max\{R,\abs{c}+\varepsilon\}+2$ and $B_0\boxin B_\pm\boxin D=D_M$ as in \lk{construction.19.8.2}{Construction\nobreakspace 19.8.2\null }.
    Then the two simplices $((B_0\boxin B_\pm\boxin D),\,H\|_D)\in(\sNest_{1,2})_0$ of \lk{lemma.19.8.3}{Lemma\nobreakspace 19.8.3\null } induce a commuting cube in $\PastR[+]{n}$ whose two inert faces are $\mathcal C(X,c,\varepsilon)$ and $\mathcal C(Y,c,\varepsilon)$ and whose four active edges are $H_0=H_{B_0}$, $H_-=H_{B_-}$, $H_+=H_{B_+}$, and $H$, identifying
    \[
      \mathcal C(Y,c,\varepsilon)\;\simeq\;\im_Y\bigl(H\circ\mathcal C(X,c,\varepsilon)\bigr)
    \]
    (\lk{definition.19.8.5}{Definition\nobreakspace 19.8.5\null }, \lk{lemma.1.3.3}{Lemma\nobreakspace 1.3.3\null }).
\end{enumerate}
\end{lemma}
\begin{proof}[prf:emod-zoom-squares]
\emph{Assertion~\lk{section*.2394}{\textup{{\textup  {(i)}}\null }}.}
The cube $D=D_M$ is collared in $H$ (\lk{section*.2071}{Lemma\nobreakspace 17.1.14\null \nobreakspace\textup{{\textup  {(i)}}\null }}), so $((B\boxin D),H\|_D)\in(\sNest_{1,1})_0$ (\lk{section*.2089}{Lemma\nobreakspace 17.1.29\null \nobreakspace\textup{{\textup  {(ii)}}\null }}).
Under \lk{corollary.19.6.3}{Corollary\nobreakspace 19.6.3\null }, this $0$-simplex defines the displayed active--inert square in $\PastR[+]{n}$ with horizontal active edges $H_B,H$ and vertical box zooms $\BZoom_{X,B},\BZoom_{Y,B}$.

\emph{Assertion~\lk{section*.2395}{\textup{{\textup  {(ii)}}\null }}.}
By \lk{section*.2390}{Lemma\nobreakspace 19.8.3\null \nobreakspace\textup{{\textup  {(i)}}\null }} with $k=1$ and $p=0$, $((B_0\boxin B_\pm\boxin D),H\|_D)\in(\sNest_{1,2})_0$ share their $d_1$-face $((B_0\boxin D),H\|_D)$.
Under \lk{corollary.19.6.3}{Corollary\nobreakspace 19.6.3\null }, they give two triangular prisms, each exhibiting the square on $B_0\boxin D$ as a composite of two active--inert squares.
Gluing them along this common face, as in \lk{lemma.19.8.4}{Lemma\nobreakspace 19.8.4\null }, gives a commuting cube in $\PastR[+]{n}$ with inert faces $\mathcal C(X,c,\varepsilon)$ and $\mathcal C(Y,c,\varepsilon)$ and active edges $H_0,H_-,H_+,H$.
Because $H_0,H_-,H_+,H$ are active and all arrows of both cut cocones are inert, \lk{lemma.1.3.3}{Lemma\nobreakspace 1.3.3\null } identifies $\mathcal C(Y,c,\varepsilon)\simeq\im_Y(H\circ\mathcal C(X,c,\varepsilon))$.
\end{proof}

\begin{lemma}[Cut cocones of two-cell normal arrays]
\label{lem:emod-cut-array-comparison}
Let $n\geq1$ and $0\leq i<n$, and use \lk{definition.14.3.12}{Definition\nobreakspace 14.3.12\null } and \lk{construction.14.3.5}{Construction\nobreakspace 14.3.5\null }.
On the two-cell grid $1^n+e_{i+1}$, write $d_2^{(i+1)}$ and $d_0^{(i+1)}$ for the lower and the upper cell in their own ordered affine coordinates, and $d_1^{(i+1)}$ for the gluing $\cup_{i+1}$ of the cells placed by $w_{i+1}\mapsto\tfrac12(w_{i+1}-1)$ and $w_{i+1}\mapsto\tfrac12(w_{i+1}+1)$.
In the standard chart of \lk{notation.14.4.15}{Notation\nobreakspace 14.4.15\null }, $d_1^{(i+1)}$ is the face operator of \lk{lemma.14.4.5}{Lemma\nobreakspace 14.4.5\null }.
The operators $d_2^{(i+1)}$ and $d_0^{(i+1)}$ differ from the face operators there by a path of charts in the contractible factor of \lk{section*.1695}{Proposition\nobreakspace 14.4.16\null \nobreakspace\textup{{\textup  {(i)}}\null }}, the same in every directed degree.
\begin{enumerate}[label=\textup{(\roman*)}]
  \item\ilb{item:emod-cut-array-comparison-normalize}
    Let $(c,\varepsilon)$ be a strong transverse cut of $Y\in\Past(\FlagR{n})$ in direction $x_{i+1}$ with end radius $R>0$ (\lk{definition.19.8.1}{Definition\nobreakspace 19.8.1\null }), fix $M>\max\{R,\abs{c}+\varepsilon\}+2$, and let $\tau\colon D^n\xrightarrow{\cong}D_M$ be the coordinatewise PL homeomorphism equal to $u_j\mapsto M u_j$ for $j\neq i+1$ and affine from $[-1,0]$ onto $[-M,c]$ and from $[0,1]$ onto $[c,M]$ in coordinate $i+1$.
    Then $F=\tau^*(Y\|_{D_M})\in\Norm_{n,0,0}$ splits across $\{u_{i+1}=0\}$ into a vertex $\widetilde Y=(F_-,F_+)\in(\Grid^{\geq0}_{n,0}(1^n+e_{i+1}))_0$ with $F=d_1^{(i+1)}\widetilde Y=F_-\cup_{i+1}F_+$.
    Moreover, putting $Y_{\mathrm{norm}}=\operatorname{int}(F)\in\Past(\FlagR{n})$, there exist $\varepsilon_0>0$ for which $(0,\varepsilon_0)$ is a strong transverse cut of $Y_{\mathrm{norm}}$ and an equivalence of cut cocones $\mathcal C(Y,c,\varepsilon)\simeq\mathcal C(Y_{\mathrm{norm}},0,\varepsilon_0)$ along an equivalence $Y\simeq Y_{\mathrm{norm}}$ in $\PastR{n}_0$.
  \item\ilb{item:emod-cut-array-comparison-charts}
    Let $k\geq0$, and let $\widetilde F\in(\Grid^{\geq0}_{n,k}(1^n+e_{i+1}))_0$ have cells $F_-=d_2^{(i+1)}\widetilde F$ and $F_+=d_0^{(i+1)}\widetilde F$ in $\Norm_{n,k,0}$, shared facet profile $C=(F_-)_{\{i+1\}}^+=(F_+)_{\{i+1\}}^-\in\Norm^{\geq n-i-1}_{n-1,k,0}$, and glued family $F=d_1^{(i+1)}\widetilde F=F_-\cup_{i+1}F_+\in\Norm_{n,k,0}$.
    Let $\delta\in(0,\tfrac12)$ be a common collar width of $F_-$ and $F_+$ (\lk{definition.13.8.7}{Definition\nobreakspace 13.8.7\null }), put $H=\operatorname{int}(F)\in\Past(\FlagR{n}\times\DSt{k})$ (\lk{corollary.13.9.4}{Corollary\nobreakspace 13.9.4\null }), $R_0=\varrho^{-1}(1-\tfrac12\delta)$, and $\varepsilon=\varrho^{-1}(\tfrac12\delta)>0$, and fix $M>\max\{R_0,\varepsilon\}+2$ with cut boxes $B_0\boxin B_\pm\boxin D_M$ (\lk{construction.19.8.2}{Construction\nobreakspace 19.8.2\null }).
    Then $H$ has end radius $R_0$, $(0,\varepsilon)$ is a strong transverse cut of $H|_t$ in direction $x_{i+1}$ for every $t\in\DSt{k}$, and there exist box charts $\phi_\pm,\phi_0\in(\Chart_0^{\mathrm{box}})_0$ lifting $B_\pm,B_0$ (\lk{construction.17.1.15}{Construction\nobreakspace 17.1.15\null }) such that, in $\Norm_{n,k,0}$,
    \[
      (\phi_\pm\times\id_{\DSt{k}})^*(H\|_{B_\pm})=F_\pm,
      \qquad
      (\phi_0\times\id_{\DSt{k}})^*(H\|_{B_0})=\operatorname{Infl}_{i+1}C.
    \]
    Consequently, in $\Mol_n$, we have
    \[
      \mol(H_{B_\pm})\;\simeq\;\mol(\operatorname{int}F_\pm),
      \qquad
      \mol(H_{B_0})\;\simeq\;(\walkingid^{n-i})^*K,
    \]
    where $K=\partial_i^+\mol(\operatorname{int}F_-)\simeq\partial_i^-\mol(\operatorname{int}F_+)\in(\Mol_i)_k$.
  \item\ilb{item:emod-cut-array-comparison-paths}
    Let $\omega\in(\Grid^{\geq0}_{n,0}(1^n+e_{i+1}))_1$ be a $1$-simplex from $\widetilde F_0$ to $\widetilde F_1$, put $G_r=\operatorname{int}(d_1^{(i+1)}\widetilde F_r)$ ($r=0,1$), and let $\delta\in(0,\tfrac12)$ be a common collar width of the two cells of $\omega$ over $\Delta^1$, setting $\varepsilon=\varrho^{-1}(\tfrac12\delta)>0$.
    Then $\operatorname{int}(d_1^{(i+1)}\omega)\in\Past(\FlagR{n}\times\Delta^1)$ induces an equivalence of cut cocones $\mathcal C(G_0,0,\varepsilon)\simeq\mathcal C(G_1,0,\varepsilon)$ in $\PastR[+]{n}$ along the path $\operatorname{int}(d_1^{(i+1)}\omega)$ in $\PastR{n}_0$.
\end{enumerate}
\end{lemma}
\begin{proof}[prf:emod-cut-array-comparison]
\emph{Assertion~\lk{section*.2397}{\textup{{\textup  {(i)}}\null }}.}
Because $M>R$, the restriction $Y\|_{D_M}$ is a normal family on $D_M$ with $\operatorname{ext}(Y\|_{D_M})=Y$ (\lk{section*.2071}{Lemma\nobreakspace 17.1.14\null \nobreakspace\textup{{\textup  {(i)}}\null }}).
Pulling back along the coordinatewise PL homeomorphism $\tau\colon D^n\xrightarrow{\cong}D_M$ with $\tau_{i+1}(0)=c$ gives $F=\tau^*(Y\|_{D_M})\in\Norm_{n,0,0}$ (\lk{section*.1651}{Lemma\nobreakspace 14.3.6\null \nobreakspace\textup{{\textup  {(i)}}\null }}).
The two half-boxes $D_M\cap\{\pm(x_{i+1}-c)\geq0\}$ are collared in $Y$ with every width less than $\min\{M-R,\varepsilon\}$, because $Y$ is invariant under translation in $x_{i+1}$ on $\{\abs{x_{i+1}-c}<\varepsilon\}$.
Hence the restrictions of $Y$ to them are normal (\lk{section*.2064}{Lemma\nobreakspace 17.1.10\null \nobreakspace\textup{{\textup  {(i)}}\null }}), and their affine pullbacks to $D^n$ are normal families $F_\pm\in\Norm_{n,0,0}$ (\lk{section*.1651}{Lemma\nobreakspace 14.3.6\null \nobreakspace\textup{{\textup  {(i)}}\null }}).
Both have the face-refined trace of $Y$ at $x_{i+1}=c$ as their profile there, so $(F_-)_{\{i+1\}}^+=(F_+)_{\{i+1\}}^-$ and $\widetilde Y=(F_-,F_+)$ is a vertex of $\Grid^{\geq0}_{n,0}(1^n+e_{i+1})$ (\lk{definition.14.3.12}{Definition\nobreakspace 14.3.12\null }).
The gluing $F_-\cup_{i+1}F_+$ agrees with $F$ on $\{u_{i+1}<0\}$, on $\{u_{i+1}>0\}$, and on a product slab around $\{u_{i+1}=0\}$ (\lk{section*.1653}{Lemma\nobreakspace 14.3.6\null \nobreakspace\textup{{\textup  {(iii)}}\null }}), so it equals $F$ (\lk{lemma.13.3.5}{Lemma\nobreakspace 13.3.5\null }).

Let $\delta\in(0,\tfrac12)$ be a collar width of $F$ (for instance, half a common collar width of $F_-$ and $F_+$, \lk{section*.1653}{Lemma\nobreakspace 14.3.6\null \nobreakspace\textup{{\textup  {(iii)}}\null }}), let $\beta_\delta\colon\R\xrightarrow{\cong}(-1,1)$ be the odd PL homeomorphism of \lk{construction.17.1.12}{Construction\nobreakspace 17.1.12\null }, and put $h=\operatorname{ext}_1(\tau)\circ(\beta_\delta^{-1}\circ\varrho)^n\colon\R^n\xrightarrow{\cong}\R^n$ (\lk{construction.17.1.18}{Construction\nobreakspace 17.1.18\null }, \lk{notation.13.6.7}{Notation\nobreakspace 13.6.7\null }).
Then $h=(h_1,\ldots,h_n)$ is a coordinatewise strictly increasing locally finite PL homeomorphism of $\R^n$ with $h_{i+1}(0)=c$, and by \lk{section*.2069}{Lemma\nobreakspace 17.1.13\null \nobreakspace\textup{{\textup  {(ii)}}\null }} and \lk{section*.1381}{Lemma\nobreakspace 13.3.3\null \nobreakspace\textup{{\textup  {(i)}}\null }},
\[
  h^*Y
  =(\beta_\delta^{-1}\circ\varrho)^n{}^*\operatorname{ext}_1(\tau)^*\operatorname{ext}(Y\|_{D_M})
  =(\beta_\delta^{-1}\circ\varrho)^n{}^*\operatorname{ext}(F)
  =(\varrho^n)^*(F^\circ)
  =\operatorname{int}(F)=Y_{\mathrm{norm}}.
\]
Let $H_u$ ($u\in[0,1]$) be the clamping path of $h$ (\lk{construction.18.1.10}{Construction\nobreakspace 18.1.10\null }, \lk{lemma.18.1.11}{Lemma\nobreakspace 18.1.11\null }); since $h$ is coordinatewise, so is $H_u$, and $\Gamma(x,u)=(H_u(x),u)$ is a coordinatewise PL flag homeomorphism of $\R^n\times[0,1]$ over $[0,1]$ with $H_0=\id_{\R^n}$ and $H_1=h$.
Put $E=\Gamma^*(Y\times\Delta^1)$ (identifying $\Delta^1=[0,1]$), a flagged-stratified family over $\Delta^1$ (\lk{lemma.18.1.13}{Lemma\nobreakspace 18.1.13\null }).
For the cut boxes $B_0\boxin B_\pm\boxin D_M$ of $(Y,c,\varepsilon)$, set $B_*(u)=H_u^{-1}(B_*)$ ($*\in\{0,-,+\}$) and $D(u)=H_u^{-1}(D_M)$.
Because $\Gamma^{-1}$ is jointly PL (\lk{lemma.13.2.7}{Lemma\nobreakspace 13.2.7\null }), these form moving box chains in $(\operatorname{BoxCh}_2)_1$; by uniform continuity of $\Gamma$ on a compact box containing $\bigcup_{u\in[0,1]}D(u)^{+1}$, \lk{lemma.17.1.8}{Lemma\nobreakspace 17.1.8\null }, and \lk{section*.2057}{Lemma\nobreakspace 17.1.7\null \nobreakspace\textup{{\textup  {(i)}}\null }}, they are fibrewise collared in $E$ with a uniform positive width.
By \lk{section*.2089}{Lemma\nobreakspace 17.1.29\null \nobreakspace\textup{{\textup  {(ii)}}\null }}, $((B_0(u)\boxin B_\pm(u)\boxin D(u))_u,\,E\|_{D(\cdot)})\in(\sNest_{0,2})_1$ are two $1$-simplices sharing $d_1$, joining $((B_0\boxin B_\pm\boxin D_M),\,Y\|_{D_M})$ at $u=0$ to $((h^{-1}(B_0)\boxin h^{-1}(B_\pm)\boxin h^{-1}(D_M)),\,Y_{\mathrm{norm}}\|_{h^{-1}(D_M)})$ at $u=1$.
The family $Y\times\Delta^1$ is clamp-invariant beyond $D_M$, and $H_u\circ\clamp_{D(u)}=\clamp_{D_M}\circ H_u$ because $H_u$ is coordinatewise increasing.
Hence $E$ is clamp-invariant beyond $D(\cdot)$, and so is $\operatorname{ext}(E\|_{D(\cdot)})$ (\lk{section*.2103}{Lemma\nobreakspace 17.1.39\null \nobreakspace\textup{{\textup  {(i)}}\null }}).
In both families $D(\cdot)$ is fibrewise collared with a common width (\lk{section*.2093}{Lemma\nobreakspace 17.1.33\null \nobreakspace\textup{{\textup  {(ii)}}\null }}), so $\operatorname{ext}(E\|_{D(\cdot)})=E$ (\lk{lemma.17.1.38}{Lemma\nobreakspace 17.1.38\null }).
Therefore the common outer face of the two $1$-simplices realizes under $\mathrm{ext}_0$ to the path $u\mapsto H_u^*Y$ from $Y$ to $Y_{\mathrm{norm}}$ in $\PastR{n}_0$.

Because $Y_{\mathrm{norm}}=h^*Y$, $Y_{\mathrm{norm}}$ is $x_j$-invariant on $\{x_j>h_j^{-1}(R)\}$ and $\{x_j<h_j^{-1}(-R)\}$ for every $1\leq j\leq n$, and $x_{i+1}$-invariant on $(h_{i+1}^{-1}(c-\varepsilon),h_{i+1}^{-1}(c+\varepsilon))\ni0$.
Put $R_{\mathrm{norm}}=\max_j\{\abs{h_j^{-1}(R)},\,\abs{h_j^{-1}(-R)}\}$, choose $\varepsilon_0>0$ with $[-\varepsilon_0,\varepsilon_0]\subset(h_{i+1}^{-1}(c-\varepsilon),h_{i+1}^{-1}(c+\varepsilon))$, choose $M_{\mathrm{norm}}>\max\{R_{\mathrm{norm}},\varepsilon_0\}+2$, and let $B_0^{\mathrm{norm}}\boxin B_\pm^{\mathrm{norm}}\boxin D_{M_{\mathrm{norm}}}$ be the cut boxes for $(Y_{\mathrm{norm}},0,\varepsilon_0)$.
Linearly interpolating endpoints over $s\in[0,1]$ from $(h^{-1}(B_0)\boxin h^{-1}(B_\pm)\boxin h^{-1}(D_M))$ to $(B_0^{\mathrm{norm}}\boxin B_\pm^{\mathrm{norm}}\boxin D_{M_{\mathrm{norm}}})$ keeps all $8$ endpoints in coordinate $i+1$ and all $6$ endpoints in every transverse coordinate strictly ordered and inside the same open coordinate ends or open cut slab of $Y_{\mathrm{norm}}$.
By compactness of $[0,1]$, all interpolated boxes are fibrewise collared in $Y_{\mathrm{norm}}\times\Delta^1$ with a uniform positive width, so \lk{section*.2089}{Lemma\nobreakspace 17.1.29\null \nobreakspace\textup{{\textup  {(ii)}}\null }} yields two $1$-simplices in $\sNest_{0,2}$ sharing $d_1$ with constant outer continuation $Y_{\mathrm{norm}}$.
Concatenating the two pairs of $1$-simplices and passing to $\PastR[+]{n}$ via \lk{corollary.19.6.3}{Corollary\nobreakspace 19.6.3\null } gives $\mathcal C(Y,c,\varepsilon)\simeq\mathcal C(Y_{\mathrm{norm}},0,\varepsilon_0)$ along $Y\simeq Y_{\mathrm{norm}}$.

\emph{Assertion~\lk{section*.2398}{\textup{{\textup  {(ii)}}\null }}.}
On $D^n=[-1,1]^n$ with coordinates $u=(u_1,\ldots,u_n)$, the common collar width $\delta\in(0,\tfrac12)$ of $F_-$ and $F_+$ gives collar width $\tfrac12\delta$ for $F=F_-\cup_{i+1}F_+$ in every coordinate (\lk{section*.1653}{Lemma\nobreakspace 14.3.6\null \nobreakspace\textup{{\textup  {(iii)}}\null }}).
Thus, for every $1\leq j\leq n$, $F^\circ$ is independent of $u_j$ on $\{u_j>1-\tfrac12\delta\}$ and on $\{u_j<-1+\tfrac12\delta\}$.
By the same clause, $F^\circ$ equals $C^\circ\times(-\tfrac12\delta,\tfrac12\delta)_{i+1}$ on $\{\abs{u_{i+1}}<\tfrac12\delta\}$ and restricts to the placed copies of $F_\pm^\circ$ on $\{\pm u_{i+1}>0\}$.
By \lk{section*.1541}{Proposition\nobreakspace 13.8.13\null \nobreakspace\textup{{\textup  {(i)}}\null }} and \lk{lemma.13.8.3}{Lemma\nobreakspace 13.8.3\null }, $H=\operatorname{int}(F)=(\varrho^n\times\id_{\DSt{k}})^*(F^\circ)$ has end radius $R_0=\varrho^{-1}(1-\tfrac12\delta)$, and $(0,\varepsilon)$ with $\varepsilon=\varrho^{-1}(\tfrac12\delta)>0$ is a strong transverse cut of $H|_t$ for every $t\in\DSt{k}$.
Since $M>\max\{R_0,\varepsilon\}+2$, we have $\varrho(M-1)>\varrho(M-2)>\varrho(R_0)=1-\tfrac12\delta$ and $0<\varrho(\tfrac\varepsilon4)<\varrho(\tfrac\varepsilon2)<\varrho(\varepsilon)=\tfrac12\delta$.

Define coordinatewise strictly increasing PL homeomorphisms $\alpha^+,\alpha^-,\alpha^0\colon D^n\xrightarrow{\cong}\varrho^n(B_+),\varrho^n(B_-),\varrho^n(B_0)$ as follows:
\begin{enumerate}[label=\textup{(\arabic*)}]
  \item For $\alpha^+$: for $j\neq i+1$, put $\alpha^+_j=\id$ on $[-(1-\tfrac12\delta),1-\tfrac12\delta]$ and extend affinely onto $[-\varrho(M-1),\varrho(M-1)]$; put $\alpha^+_{i+1}(w)=\tfrac12(w+1)$ on $[-1+\tfrac12\delta,1-\delta]$, and extend affinely on $[-1,-1+\tfrac12\delta]$ onto $[-\varrho(\tfrac\varepsilon2),\tfrac14\delta]$ and on $[1-\delta,1]$ onto $[1-\tfrac12\delta,\varrho(M-1)]$.
  \item For $\alpha^-$: put $\alpha^-_j=\alpha^+_j$ for $j\neq i+1$ and $\alpha^-_{i+1}(w)=-\alpha^+_{i+1}(-w)$.
  \item For $\alpha^0$: for $j\neq i+1$, put $\alpha^0_j=\id$ on $[-(1-\tfrac12\delta),1-\tfrac12\delta]$ and extend affinely onto $[-\varrho(M-2),\varrho(M-2)]$; put $\alpha^0_{i+1}(w)=\varrho(\tfrac\varepsilon4)\,w$.
\end{enumerate}
Set $\phi_*=\varrho^{-n}\circ\alpha^*\in(\Chart_0^{\mathrm{box}})_0$ ($*\in\{+,-,0\}$), lifting $B_\pm$ and $B_0$ (\lk{lemma.13.8.3}{Lemma\nobreakspace 13.8.3\null }, \lk{construction.17.1.15}{Construction\nobreakspace 17.1.15\null }).
On $\mathring D^n\times\DSt{k}$, write $\iota^\pm(w)=(w_1,\ldots,w_i,\tfrac12(w_{i+1}\pm1),w_{i+2},\ldots,w_n)$.
Let $w\in\mathring D^n$ and $t\in\DSt{k}$, and consider a coordinate in which $\alpha^\pm(w)$ and $\iota^\pm(w)$ differ.
In a coordinate $j\neq i+1$ or at the outer end of coordinate $i+1$, both values lie in $(1-\tfrac12\delta,1)$ or both lie in $(-1,-1+\tfrac12\delta)$.
At the inner end of coordinate $i+1$, both values lie in $(-\tfrac12\delta,\tfrac12\delta)$.
On each of these intervals $F^\circ$ is independent of the coordinate.
Hence $(\alpha^\pm(w),t)$ and $(\iota^\pm(w),t)$ lie in the same stratum of $F^\circ$, so $(\alpha^\pm\times\id_{\DSt{k}})^{-1}(S)=(\iota^\pm\times\id_{\DSt{k}})^{-1}(S)$ for every stratum $S\in F^\circ$.
Taking connected components gives
\[
  \bigl((\phi_\pm\times\id_{\DSt{k}})^*(H\|_{B_\pm})\bigr)^\circ
  =(\alpha^\pm\times\id_{\DSt{k}})^*(F^\circ)
  =(\iota^\pm\times\id_{\DSt{k}})^*(F^\circ)
  =F_\pm^\circ
\]
(\lk{section*.1381}{Lemma\nobreakspace 13.3.3\null \nobreakspace\textup{{\textup  {(i)}}\null }}).
Because both $(\phi_\pm\times\id_{\DSt{k}})^*(H\|_{B_\pm})$ and $F_\pm$ belong to $\Norm_{n,k,0}$ (\lk{lemma.19.8.3}{Lemma\nobreakspace 19.8.3\null }, \lk{section*.2064}{Lemma\nobreakspace 17.1.10\null \nobreakspace\textup{{\textup  {(i)}}\null }}), \lk{lemma.13.8.9}{Lemma\nobreakspace 13.8.9\null } yields $(\phi_\pm\times\id_{\DSt{k}})^*(H\|_{B_\pm})=F_\pm$.
For every $w\in\mathring D^n$, $\alpha^0_{i+1}(w_{i+1})\in(-\varrho(\tfrac\varepsilon4),\varrho(\tfrac\varepsilon4))\subset(-\tfrac12\delta,\tfrac12\delta)$ while every moved coordinate $j\neq i+1$ stays in the outer collar of $C$ of width $\tfrac12\delta$ (\lk{lemma.13.8.8}{Lemma\nobreakspace 13.8.8\null }); hence $(\alpha^0\times\id_{\DSt{k}})^*(F^\circ)=(\operatorname{Infl}_{i+1}C)^\circ$ (\lk{section*.1649}{Construction\nobreakspace 14.3.5\null \nobreakspace\textup{{\textup  {(1)}}\null }}), and \lk{lemma.13.8.9}{Lemma\nobreakspace 13.8.9\null } gives $(\phi_0\times\id_{\DSt{k}})^*(H\|_{B_0})=\operatorname{Infl}_{i+1}C$.

By \lk{lemma.17.1.26}{Lemma\nobreakspace 17.1.26\null }, \lk{proposition.17.1.27}{Proposition\nobreakspace 17.1.27\null }, and \lk{corollary.17.1.43}{Corollary\nobreakspace 17.1.43\null }, this identifies $H_{B_\pm}\simeq\operatorname{int}(F_\pm)$ and $H_{B_0}\simeq\operatorname{int}(\operatorname{Infl}_{i+1}C)$ in $\PastR{n}_k$, whence $\mol(H_{B_\pm})\simeq\mol(\operatorname{int}F_\pm)$.
Put $t=n-i-1\geq0$ and $D_{\mathrm{face}}=\partial_{\{i+1,\ldots,n-1\}}^{(-,\ldots,-)}C\in\Norm_{i,k,0}$ (with $D_{\mathrm{face}}=C$ when $t=0$).
By \lk{corollary.14.3.11}{Corollary\nobreakspace 14.3.11\null }, $C\simeq\operatorname{Infl}^t D_{\mathrm{face}}$ in $\Norm^{\geq t}_{n-1,k}$, so \lk{section*.1652}{Lemma\nobreakspace 14.3.6\null \nobreakspace\textup{{\textup  {(ii)}}\null }} yields $\operatorname{Infl}_{i+1}C\simeq\operatorname{Infl}_{i+1}(\operatorname{Infl}^t D_{\mathrm{face}})=\operatorname{Infl}^{n-i}D_{\mathrm{face}}$.
Applying $\operatorname{int}$ (\lk{proposition.13.8.17}{Proposition\nobreakspace 13.8.17\null }, \lk{corollary.13.9.4}{Corollary\nobreakspace 13.9.4\null }) and $\mol$ (\lk{section*.2039}{Proposition\nobreakspace 16.1.11\null \nobreakspace\textup{{\textup  {(ii)}}\null }}) gives $\mol(H_{B_0})\simeq(\walkingid^{n-i})^*\mol(\operatorname{int}D_{\mathrm{face}})$.
By transitivity of collar profiles (\lk{lemma.13.8.8}{Lemma\nobreakspace 13.8.8\null }), $D_{\mathrm{face}}=\partial_{\{i+1,\ldots,n\}}^{(+,-,\ldots,-)}F_-=\partial_{\{i+1,\ldots,n\}}^{(-,-,\ldots,-)}F_+$, so \lk{section*.2038}{Proposition\nobreakspace 16.1.11\null \nobreakspace\textup{{\textup  {(i)}}\null }} identifies $\mol(\operatorname{int}D_{\mathrm{face}})\simeq\partial_i^+\mol(\operatorname{int}F_-)\simeq\partial_i^-\mol(\operatorname{int}F_+)$.

\emph{Assertion~\lk{section*.2399}{\textup{{\textup  {(iii)}}\null }}.}
Gluing the two cells of $\omega$ across $\{u_{i+1}=0\}$ gives $F_\omega=d_1^{(i+1)}\omega\in\Norm_{n,0,1}$ (\lk{section*.1653}{Lemma\nobreakspace 14.3.6\null \nobreakspace\textup{{\textup  {(iii)}}\null }}) with outer collar width $\tfrac12\delta$ and central slab $\{\abs{u_{i+1}}<\tfrac12\delta\}$ over $\Delta^1$.
Hence $W=\operatorname{int}(F_\omega)\in\Past(\FlagR{n}\times\Delta^1)$ has uniform end radius $R_0=\varrho^{-1}(1-\tfrac12\delta)$ and uniform strong transverse cut $(0,\varepsilon)$ with $\varepsilon=\varrho^{-1}(\tfrac12\delta)$ over $\Delta^1$.
Choosing constant $M>\max\{R_0,\varepsilon\}+2$ and applying \lk{section*.2390}{Lemma\nobreakspace 19.8.3\null \nobreakspace\textup{{\textup  {(i)}}\null }} with $k=0$ and $p=1$ gives two $1$-simplices $((B_0\boxin B_\pm\boxin D_M),\,W\|_{D_M})\in(\sNest_{0,2})_1$ sharing $d_1$, which under \lk{corollary.19.6.3}{Corollary\nobreakspace 19.6.3\null } exhibit $\mathcal C(G_0,0,\varepsilon)\simeq\mathcal C(G_1,0,\varepsilon)$ along the path $W$ in $\PastR{n}_0$.
\end{proof}

\begin{lemma}[The upper half-space zoom of a stacked globe maps to $g_2$]
\label{lem:emod-stacked-globe-orientation}
Let $n\geq1$ and $0\leq i<n$, and set $W=c_n\circ_i c_n=c_n\amalg_{c_i}c_n\in\Mol_n$.
Write $g_1=\mathrm{in}_1$ and $g_2=\mathrm{in}_2$ for the two $n$-generators of $W$, in the order of \lk{notation.1.1.10}{Notation\nobreakspace 1.1.10\null }.
Let $\widetilde X\in(\Grid^{\geq0}_{n,0}(1^n+e_{i+1}))_0$ represent $(c_n,c_n)$ under the equivalence
\[
  \abs{\Grid^{\geq0}_{n,\bullet}(1^n+e_{i+1})}
  \xrightarrow{\;\simeq\;}
  \ArrayR{n}_\bullet(1^n+e_{i+1})
  \xrightarrow{\;\simeq\;}
  (\Mol_n\times_{\Mol_i}\Mol_n)_\bullet
\]
(\lk{proposition.14.4.16}{Proposition\nobreakspace 14.4.16\null }, \lk{theorem.14.5.11}{Theorem\nobreakspace 14.5.11\null }, \lk{theorem.15.4.2}{Theorem\nobreakspace 15.4.2\null }), put $X=\operatorname{int}(d_1^{(i+1)}\widetilde X)$ with its strong transverse cut $(0,\varepsilon)$ and upper cut box $B_+$ of \lk{section*.2398}{Lemma\nobreakspace 19.8.7\null \nobreakspace\textup{{\textup  {(ii)}}\null }}.
Then $\mol(\BZoom_{X,B_+})=g_2$.
\end{lemma}
\begin{proof}[prf:emod-stacked-globe-orientation]
By \lk{construction.14.4.21}{Construction\nobreakspace 14.4.21\null } and \lk{lemma.1.1.23}{Lemma\nobreakspace 1.1.23\null }, the faces $d_2^{(i+1)}$, $d_1^{(i+1)}$, $d_0^{(i+1)}$ correspond, naturally in the directed degree, to restriction along $\mathrm{in}_1$, $\nabla_{i,n}$, $\mathrm{in}_2$.
Hence $\mol$ carries the glued face to the composite of $\nabla_{i,n}^*$ with the inverse of the descent equivalence (\lk{section*.2028}{Theorem\nobreakspace 15.4.2\null \nobreakspace\textup{{\textup  {(i)}}\null }}, \lk{section*.277}{Theorem\nobreakspace 3.2.3\null \nobreakspace\textup{{\textup  {(iii)}}\null }}).
This inverse is a left Kan extension (\lk{section*.279}{Proof of\space Theorem\nobreakspace 3.2.3\null }), so it forms pushouts over the $i$-faces on objects and on arrows, and $\nabla_{i,n}^*$ does not change the functor underlying an arrow.
In particular $\mol(X)\simeq W$.

By \lk{section*.2398}{Lemma\nobreakspace 19.8.7\null \nobreakspace\textup{{\textup  {(ii)}}\null }}, $\mol(X_{B_+})\simeq c_n$.
The zoom is inert by \lk{theorem.19.7.2}{Theorem\nobreakspace 19.7.2\null }.
Thus its image belongs to the discrete generator space
\[
  \Map_{(\Mol_n^+)^{\Inert}}(c_n,W)\simeq\Gen_n(W)=\{g_1,g_2\}
\]
by \lk{proposition.7.3.18}{Proposition\nobreakspace 7.3.18\null }.
Since $\nabla_{i,n}\circ\sigma_i^+=\mathrm{in}_2\circ\sigma_i^+$ is inert (\lk{notation.1.1.10}{Notation\nobreakspace 1.1.10\null }, \lk{section*.277}{Theorem\nobreakspace 3.2.3\null \nobreakspace\textup{{\textup  {(iii)}}\null }}), we have $\partial_i^+(\nabla_{i,n})\simeq\id_{c_i}=\partial_i^-(\id_{c_n})$ (\lk{definition.3.1.10}{Definition\nobreakspace 3.1.10\null }, \lk{lemma.3.1.3}{Lemma\nobreakspace 3.1.3\null }); hence $(\nabla_{i,n},\id_{c_n})\colon(c_n,c_n)\to(W,c_n)$ is a morphism in $\Mol_n\times_{\Mol_i}\Mol_n$.
By \lk{section*.1666}{Lemma\nobreakspace 14.3.14\null \nobreakspace\textup{{\textup  {(i)}}\null }}, pick $\widetilde H\in(\Grid^{\geq0}_{n,1}(1^n+e_{i+1}))_0$ representing $(\nabla_{i,n},\id_{c_n})$, with source vertex $\widetilde X'=d_1^{\mathrm{dir}}\widetilde H$, cells $F_-=d_2^{(i+1)}\widetilde H$ and $F_+=d_0^{(i+1)}\widetilde H$ in $\Norm_{n,1,0}$, glued family $F=F_-\cup_{i+1}F_+$, and $H=\operatorname{int}(F)\colon X'\actto Y'$ in $\Past(\FlagR{n}\times\DSt{1})$.
Because $\Aut_{\Mol_n}(c_n)\simeq\ast$ and $\Aut_{\Mol_i}(c_i)\simeq\ast$, the fibre of $(\Mol_n\times_{\Mol_i}\Mol_n)^{\simeq}$ over $(c_n,c_n)$ is contractible, so $\widetilde X$ and $\widetilde X'$ lie in the same path component of the Kan complex $\Grid^{\geq0}_{n,0}(1^n+e_{i+1})$ and are joined by a $1$-simplex $\gamma\in(\Grid^{\geq0}_{n,0}(1^n+e_{i+1}))_1$.

Let $\delta\in(0,\tfrac12)$ be a common collar width of $F_-$ and $F_+$, put $R_0=\varrho^{-1}(1-\tfrac12\delta)$ and $\varepsilon'=\varrho^{-1}(\tfrac12\delta)$, and fix $M'>\max\{R_0,\varepsilon'\}+2$ with cut boxes $B'_0\boxin B'_\pm\boxin D_{M'}$ (\lk{construction.19.8.2}{Construction\nobreakspace 19.8.2\null }).
For every sufficiently small $\varepsilon''>0$, \lk{section*.2399}{Lemma\nobreakspace 19.8.7\null \nobreakspace\textup{{\textup  {(iii)}}\null }} gives an equivalence $\mathcal C(X,0,\varepsilon'')\simeq\mathcal C(X',0,\varepsilon'')$ along $\gamma$.
By \lk{lemma.19.8.4}{Lemma\nobreakspace 19.8.4\null }, these cocones are equivalent to $\mathcal C(X,0,\varepsilon)$ and $\mathcal C(X',0,\varepsilon')$.
The resulting equivalence of $W$ fixes $g_1$ and $g_2$, because $(g_1,g_2)$ is the unique ordered pair $(a,b)$ of distinct $n$-generators of $W$ with $a\sigma_i^+=b\sigma_i^-$ (\lk{section*.277}{Theorem\nobreakspace 3.2.3\null \nobreakspace\textup{{\textup  {(iii)}}\null }}, \lk{notation.1.1.10}{Notation\nobreakspace 1.1.10\null }).
So it suffices to prove $\mol(\BZoom_{X',B'_+})=g_2$.

By the description of the glued face above, $\mol(H)\simeq\nabla_{i,n}\amalg_{c_i}\id_{c_n}\colon W\actto W\amalg_{c_i}c_n$.
By \lk{section*.2398}{Lemma\nobreakspace 19.8.7\null \nobreakspace\textup{{\textup  {(ii)}}\null }} and \lk{lemma.19.8.3}{Lemma\nobreakspace 19.8.3\null }, $B'_+$ is collared in $H$ over $\DSt{1}$ and $\mol(H_{B'_+})\simeq\mol(\operatorname{int}F_+)\simeq\id_{c_n}$.
Applying \lk{section*.2394}{Lemma\nobreakspace 19.8.6\null \nobreakspace\textup{{\textup  {(i)}}\null }} yields a commutative active--inert square in $\PastR[+]{n}$,
\[
  \dg{184}{137.82182pt}{35.28703pt}{31.85463pt}
\]
Applying $\mol$ (\lk{theorem.19.7.2}{Theorem\nobreakspace 19.7.2\null }) gives $\mol(H)\circ\mol(\BZoom_{X',B'_+})\simeq\mol(\BZoom_{Y',B'_+})\circ\mol(H_{B'_+})$, which is inert because $\mol(H_{B'_+})\simeq\id_{c_n}$ is an equivalence (\lk{theorem.7.1.41}{Theorem\nobreakspace 7.1.41\null }).
Suppose for contradiction that $\mol(\BZoom_{X',B'_+})=g_1$.
Applying $\rho_n$ (\lk{construction.7.1.44}{Construction\nobreakspace 7.1.44\null }) gives $\rho_n(\mol(H)\circ g_1)\simeq\mathrm{in}_{12}\circ\nabla_{i,n}$, with $\mathrm{in}_{12}\colon W\inertto W\amalg_{c_i}c_n$ inert (\lk{section*.277}{Theorem\nobreakspace 3.2.3\null \nobreakspace\textup{{\textup  {(iii)}}\null }}).
Since $\rho_n(\mol(H)\circ g_1)$ is inert, right cancellation (\lk{proposition.1.2.15}{Proposition\nobreakspace 1.2.15\null }\lk{section*.86}{\textup{{\textup  {(iv)}}\null }}--\lk{section*.87}{\textup{{\textup  {(v)}}\null }}) forces the active morphism $\nabla_{i,n}$ (\lk{definition.1.2.11}{Definition\nobreakspace 1.2.11\null }, \lk{section*.83}{Proposition\nobreakspace 1.2.15\null \nobreakspace\textup{{\textup  {(i)}}\null }}) to be an equivalence.
This contradicts $\Gen_n(W)=\{g_1,g_2\}\not\simeq\Gen_n(c_n)\simeq\ast$.
Hence $\mol(\BZoom_{X',B'_+})=g_2$.
\end{proof}

\begin{lemma}[The Cut Lemma]
\label{lem:emod-cut-lemma}
Let $n\geq1$ and $0\leq i<n$.
\begin{enumerate}[label=\textup{(\roman*)}]
  \item\ilb{item:emod-cut-lemma-geometric-cocones-realize-molecular-composites}
    For every compact pasting diagram $Y\in\Past(\FlagR{n})$ with a strong transverse cut $(c,\varepsilon)$ in direction $x_{i+1}$ (\lk{definition.19.8.1}{Definition\nobreakspace 19.8.1\null }), the Escape Moduli equivalence $\mol\colon\PastR[+]{n}\xrightarrow{\simeq}\Mol_n^+$ (\lk{theorem.19.7.2}{Theorem\nobreakspace 19.7.2\null }) identifies $\mol\mathcal C(Y,c,\varepsilon)$ (\lk{definition.19.8.5}{Definition\nobreakspace 19.8.5\null }) with the binary composite cocone of \lk{construction.7.4.1}{Construction\nobreakspace 7.4.1\null } exhibiting
    \[
      \mol Y\;\simeq\;\mol Y_+\circ_i\mol Y_-
    \]
    along $K=\partial_i^+\mol Y_-\simeq\partial_i^-\mol Y_+\in\Mol_i$ with $\mol Y_0\simeq(\walkingid^{n-i})^*K$.
    Under this identification, $Y_-\inertto Y$ is the source-factor inclusion $\mol Y_-\inertto\mol Y_+\circ_i\mol Y_-$, $Y_+\inertto Y$ is the target-factor inclusion $\mol Y_+\inertto\mol Y_+\circ_i\mol Y_-$, and $Y_0\inertto Y_\mp$ are the $i$-target and $i$-source inclusions.
  \item\ilb{item:emod-cut-lemma-binary-composite-realized-strong}
    Every binary composite cocone in $\Mol_n^+$ (\lk{construction.7.4.1}{Construction\nobreakspace 7.4.1\null }) arises up to equivalence as $\mol\mathcal C(Y,c,\varepsilon)$ for a strong transverse cut $(c,\varepsilon)$ of a compact pasting diagram $Y\in\Past(\FlagR{n})$.
\end{enumerate}
\end{lemma}
\begin{proof}[prf:emod-cut-lemma]
By \lk{proposition.14.4.16}{Proposition\nobreakspace 14.4.16\null }, \lk{theorem.14.5.11}{Theorem\nobreakspace 14.5.11\null }, and \lk{theorem.15.4.2}{Theorem\nobreakspace 15.4.2\null }, spatial Segalness in direction $i+1$ yields equivalences in $\Fun(\Delta^{\op},\Spa)$,
\begin{equation}\label{eq:emod-cut-two-cell-arrays}
  \abs{\Grid^{\geq0}_{n,\bullet}(1^n+e_{i+1})}
  \xrightarrow{\;\simeq\;}
  \ArrayR{n}_\bullet(1^n+e_{i+1})
  \xrightarrow{\;\simeq\;}
  (\Mol_n\times_{\Mol_i}\Mol_n)_\bullet.
\end{equation}

\emph{Step~1: $\mol Y_0\simeq(\walkingid^{n-i})^*K$, and $\mathcal C(Y,c,\varepsilon)$ is equivalent to an inert image of a stacked-globe cut cocone.}
By \lk{section*.2397}{Lemma\nobreakspace 19.8.7\null \nobreakspace\textup{{\textup  {(i)}}\null }}, $(Y,c,\varepsilon)$ normalizes to $\widetilde Y\in(\Grid^{\geq0}_{n,0}(1^n+e_{i+1}))_0$ with $Y_{\mathrm{norm}}=\operatorname{int}(d_1^{(i+1)}\widetilde Y)$ and an equivalence $\mathcal C(Y,c,\varepsilon)\simeq\mathcal C(Y_{\mathrm{norm}},0,\varepsilon_0)$.
By \lk{section*.2398}{Lemma\nobreakspace 19.8.7\null \nobreakspace\textup{{\textup  {(ii)}}\null }}, we have $\mol Y_0\simeq(\walkingid^{n-i})^*K$ with $K=\partial_i^+\mol Y_-\simeq\partial_i^-\mol Y_+\in\Mol_i$.
The identity of $c_d$ is initial in the full subcategory $\Mol_d$ of the coslice under $c_d$ on active arrows (\lk{definition.3.1.1}{Definition\nobreakspace 3.1.1\null }).
For a composable pair $(P_-,P_+,\theta)$ with $\theta\colon\partial_i^+P_-\simeq\partial_i^-P_+$, the mapping space from $(c_n,c_n,\id_{c_i})$ is
\[
  \Map_{\Mol_n}(c_n,P_-)
  \mathop{\times}_{\Map_{\Mol_i}(c_i,\partial_i^-P_+)}
  \Map_{\Mol_n}(c_n,P_+).
\]
The two maps to the base are $\theta\circ\partial_i^+(-)$ and $\partial_i^-(-)$, using the globe-face identifications.
This homotopy pullback is contractible by the initiality of the marked globes in dimensions $n$ and $i$.
Because $(c_n,c_n)$ is initial in $\Mol_n\times_{\Mol_i}\Mol_n$, Kan fibrancy (\lk{section*.1666}{Lemma\nobreakspace 14.3.14\null \nobreakspace\textup{{\textup  {(i)}}\null }}) and \lk{equation.19.5}{Equation\nobreakspace 19.5\null } give $\widetilde h\in(\Grid^{\geq0}_{n,1}(1^n+e_{i+1}))_0$ from a vertex $\widetilde G$ in the component of $(c_n,c_n)$ to a vertex $\widetilde Y'$, together with a $1$-simplex $\omega\in(\Grid^{\geq0}_{n,0}(1^n+e_{i+1}))_1$ from $\widetilde Y'$ to $\widetilde Y$.
Put $h=\operatorname{int}(d_1^{(i+1)}\widetilde h)\colon G\actto Y'$ in $\Past(\FlagR{n}\times\DSt{1})$.
Choose $\delta\in(0,\tfrac12)$ smaller than a common collar width of the cells of $\widetilde Y$, $\omega$, and $\widetilde h$, and set $\varepsilon'=\min\{\varepsilon_0,\varrho^{-1}(\tfrac12\delta)\}>0$.
By \lk{lemma.19.8.4}{Lemma\nobreakspace 19.8.4\null }, \lk{section*.2398}{Lemma\nobreakspace 19.8.7\null \nobreakspace\textup{{\textup  {(ii)}}\null }}, \lk{section*.2399}{Lemma\nobreakspace 19.8.7\null \nobreakspace\textup{{\textup  {(iii)}}\null }}, and \lk{section*.2395}{Lemma\nobreakspace 19.8.6\null \nobreakspace\textup{{\textup  {(ii)}}\null }}, we obtain equivalences of cut cocones
\[
  \mathcal C(Y,c,\varepsilon)
  \;\simeq\;
  \mathcal C(Y_{\mathrm{norm}},0,\varepsilon')
  \;\simeq\;
  \mathcal C(Y',0,\varepsilon')
  \;\simeq\;
  \im_{Y'}\bigl(h\circ\mathcal C(G,0,\varepsilon')\bigr).
\]

\emph{Step~2: $\mol\mathcal C(G,0,\varepsilon')$ is the inert span $c_n\leftarrowtail(\walkingid^{n-i})^*c_i\inertto c_n$ over $W=c_n\circ_i c_n$, with $G_{B_-}\inertto G$ mapping to $g_1$ and $G_{B_+}\inertto G$ to $g_2$.}
By \lk{section*.2398}{Lemma\nobreakspace 19.8.7\null \nobreakspace\textup{{\textup  {(ii)}}\null }} and \lk{section*.277}{Theorem\nobreakspace 3.2.3\null \nobreakspace\textup{{\textup  {(iii)}}\null }}, $\mol(G)\simeq W=c_n\circ_i c_n=c_n\amalg_{c_i}c_n$, $\mol(G_{B_\pm})\simeq c_n$, and $\mol(G_{B_0})\simeq(\walkingid^{n-i})^*c_i$.
By \lk{proposition.7.3.18}{Proposition\nobreakspace 7.3.18\null }, for $(P,k)=(c_n,n)$ and $(P,k)=((\walkingid^{n-i})^*c_i,i)$, $\Map_{\Mol_n^+}(P,W)\simeq\Map_{\Catn{n}}(P,W)$ is $0$-truncated and $\Map_{(\Mol_n^+)^{\Inert}}(P,W)\simeq\Gen_k(W)$.
In the notation of \lk{notation.1.1.10}{Notation\nobreakspace 1.1.10\null },
\begin{equations*}[rCl]
  \Gen_n(W) & = & \{g_1,g_2\}, \\
  \Gen_i(W) & = & \{g_1\circ\sigma_i^-,\; g_1\circ\sigma_i^+=g_2\circ\sigma_i^-,\; g_2\circ\sigma_i^+\}.
\end{equations*}
Hence $\mol$ sends $\BZoom_{G,B_\pm}$ to $z_\pm\in\{g_1,g_2\}$ and $\BZoom_{G,B_0}$ to some $z_0\in\Gen_i(W)$.
It sends the two short arrows to inert maps $\alpha,\beta\colon c_i\inertto c_n$ in $\Theta_n$ (\lk{section*.776}{Proposition\nobreakspace 7.3.15\null \nobreakspace\textup{{\textup  {(iii)}}\null }}), so $\alpha,\beta\in\{\sigma_i^-,\sigma_i^+\}$, the two $i$-generators of $c_n$.
The square gives $z_0=z_-\circ\alpha=z_+\circ\beta$.
Moreover, because $\Aut_{\Mol_n}(c_n)\simeq\ast$ and $\Aut_{\Mol_i}(c_i)\simeq\ast$, every two vertices $\widetilde G_1,\widetilde G_2$ representing $(c_n,c_n)$ lie in the same path component of the Kan complex $\Grid^{\geq0}_{n,0}(1^n+e_{i+1})$ and are joined by a $1$-simplex, so their cut cocones are equivalent by \lk{section*.2399}{Lemma\nobreakspace 19.8.7\null \nobreakspace\textup{{\textup  {(iii)}}\null }} and \lk{lemma.19.8.4}{Lemma\nobreakspace 19.8.4\null }; thus the pair $(z_-,z_+)$ depends only on $(n,i)$.
If $z_-=z_+$, Step~1 would force $\mol Y_-\simeq\mol Y_+$ for every cut diagram, contradicting $Y=\GlobeR{n}{n}$ cut at $c>R_Y$ (with $0<\varepsilon<c-R_Y$ for an end radius $R_Y>0$ of $\GlobeR{n}{n}$), where $Y_-=\GlobeR{n}{n}$ and $Y_+=\GlobeR{i}{i}\times\R^{n-i}$, giving $\mol Y_-\simeq c_n$ and $\mol Y_+\simeq(\walkingid^{n-i})^*c_i$ (\lk{proposition.13.7.4}{Proposition\nobreakspace 13.7.4\null }, \lk{proposition.16.1.12}{Proposition\nobreakspace 16.1.12\null }, \lk{section*.2039}{Proposition\nobreakspace 16.1.11\null \nobreakspace\textup{{\textup  {(ii)}}\null }}).
Hence $\{z_-,z_+\}=\{g_1,g_2\}$ and $z_0=g_1\circ\sigma_i^+=g_2\circ\sigma_i^-$.
By \lk{lemma.19.8.8}{Lemma\nobreakspace 19.8.8\null }, $z_+=g_2$, and therefore $z_-=g_1$.

\emph{Step~3: conclusion for~\lk{section*.2402}{\textup{{\textup  {(i)}}\null }} and~\lk{section*.2403}{\textup{{\textup  {(ii)}}\null }}.}
Let $(P,p)$ and $(Q,q)$, matched over $(R,r)$, be the composable pair represented by $\widetilde Y'$, so that $P\simeq\mol Y_-$, $Q\simeq\mol Y_+$, and $R\simeq K$.
The inverse of the descent equivalence \lk{section*.277}{Theorem\nobreakspace 3.2.3\null \nobreakspace\textup{{\textup  {(iii)}}\null }} carries the initial arrow represented by $\widetilde h$ to $p\amalg_rq$, as an arrow from $\id_W$ under $W$ (\lk{section*.279}{Proof of\space Theorem\nobreakspace 3.2.3\null }).
Taking the glued face precomposes both marks with $\nabla_{i,n}$ and leaves the functor $p\amalg_rq$ unchanged (\lk{construction.14.4.21}{Construction\nobreakspace 14.4.21\null }, \lk{lemma.1.1.23}{Lemma\nobreakspace 1.1.23\null }, \lk{section*.2028}{Theorem\nobreakspace 15.4.2\null \nobreakspace\textup{{\textup  {(i)}}\null }}).
Hence $\mol(h)\simeq p\amalg_rq$, with target $\mol Y'\simeq P\amalg_RQ$.
With the equivalence $e\colon\mol Y'\xrightarrow{\simeq}\mol Y$ of Step~1,
\[
  \mol\mathcal C(Y,c,\varepsilon)
  \;\simeq\;
  \im_{\mol Y}\bigl(e\circ\mol(h)\circ\mol\mathcal C(G,0,\varepsilon')\bigr).
\]
By Step~2 and \lk{construction.7.4.1}{Construction\nobreakspace 7.4.1\null }, this is the binary composite cocone exhibiting $\mol Y\simeq\mol Y_+\circ_i\mol Y_-$ along $K$, with $Y_-\inertto Y$ as source factor and $Y_+\inertto Y$ as target factor.
This proves~\lk{section*.2402}{\textup{{\textup  {(i)}}\null }}.
For~\lk{section*.2403}{\textup{{\textup  {(ii)}}\null }}, every binary composite $Q\circ_i P$ along $K\in\Mol_i$ corresponds under \lk{equation.19.5}{Equation\nobreakspace 19.5\null } to a vertex $\widetilde Y\in(\Grid^{\geq0}_{n,0}(1^n+e_{i+1}))_0$, whose glued interior $Y=\operatorname{int}(d_1^{(i+1)}\widetilde Y)$ carries the strong transverse cut $(0,\varepsilon)$ of \lk{section*.2398}{Lemma\nobreakspace 19.8.7\null \nobreakspace\textup{{\textup  {(ii)}}\null }} and realizes that binary composite cocone by~\lk{section*.2402}{\textup{{\textup  {(i)}}\null }}.
\end{proof}

\endgroup 
\begingroup 
\nn{}

\chapter[Grid diagrams, exit paths, and constructible sheaves]{Grid diagrams, exit paths, and constructible sheaves}\label{chap:exit-nerve}

On grid diagrams, the Escape Moduli equivalence $\mol\colon\PastR[+]{n}\xrightarrow{\simeq}\Mol_n^+$ (\lk{theorem.19.7.2}{Theorem\nobreakspace 19.7.2\null }) restricts to an equivalence $\mol\colon\Theta(\FlagR{n})\xrightarrow{\simeq}\Theta_n$ (\lk{theorem.20.1.7}{Theorem\nobreakspace 20.1.7\null }).
The path component of a grid diagram is contractible (\lk{remark.20.1.8}{Remark\nobreakspace 20.1.8\null }).
The mapping spaces into grid diagrams agree with those in $\Catn{n}$ (\lk{corollary.20.1.9}{Corollary\nobreakspace 20.1.9\null }).
In dimension~$1$, endpoint ancestry computes $\mol$ (\lk{proposition.20.1.13}{Proposition\nobreakspace 20.1.13\null }).
The Segal presheaves on $\PastR[+]{n}$ are those that satisfy excision for strong transverse cuts (\lk{definition.20.1.16}{Definition\nobreakspace 20.1.16\null }).
By the Geometric Nerve Theorem (\lk{theorem.20.1.18}{Theorem\nobreakspace 20.1.18\null }), restriction to grid diagrams is an equivalence $\Seg(\PastR[+]{n})\xrightarrow{\simeq}\Seg(\Theta_n)$.
The globe collapses detect univalence (\lk{corollary.20.1.21}{Corollary\nobreakspace 20.1.21\null }).

By the Exit-Path Theorem (\lk{theorem.20.6.12}{Theorem\nobreakspace 20.6.12\null }), the atomic windows into an escaping pasting diagram $Y$ form the opposite of its exit-path $\infty$-category, $\omega\colon\Win(Y)\xrightarrow{\simeq}\Exit_n^{\op}(Y)$, naturally in $Y\in(\PastR[+]{n})^{\Inert}$.
Hence the union $\Str_k(Y)$ of the strata of codimension~$k$ has the homotopy type of the space of $k$-generators, $\Sing(\Str_k(Y))\simeq\Gen_k(\mol Y)$ (\lk{corollary.20.6.13}{Corollary\nobreakspace 20.6.13\null }).
If $Y$ is compact, then $\Map_{\PastR[+]{n}}(\GlobeR{0}{n},Y)\simeq\Sing(\Str_0(Y))$ (\lk{corollary.20.7.1}{Corollary\nobreakspace 20.7.1\null }).
If $Y$ is compact, then $\mol Y$ is $1$-discrete if and only if every stratum of positive codimension is contractible (\lk{corollary.20.7.2}{Corollary\nobreakspace 20.7.2\null }).
The exit-path $\infty$-category of a grid diagram is equivalent to the poset of its strata ordered by inclusion into closures (\lk{proposition.20.7.5}{Proposition\nobreakspace 20.7.5\null }).
For compact $Y$, exodromy then gives the equivalence $\Shv^{\mathrm{cbl}}(\R^n,Y)\simeq(\Cpd_n)_{/\Gen(\mol Y)}$ (\lk{corollary.20.7.8}{Corollary\nobreakspace 20.7.8\null }).

This chapter relies on \lk{section.A.3}{Section\nobreakspace A.3\null }, \lk{section.A.4}{Section\nobreakspace A.4\null }, \lk{section.A.9}{Section\nobreakspace A.9\null }, \lk{section.A.11}{Section\nobreakspace A.11\null }, and \lk{section.A.12}{Section\nobreakspace A.12\null } of the literature appendix.

\section{Grid diagrams and the geometric nerve}\label{sec:exit-grid-nerve}

Grid diagrams (\lk{definition.20.1.2}{Definition\nobreakspace 20.1.2\null }) are the pasting diagrams obtained by iterating hyperplane diagrams.
Under $\mol$ they realize $\Theta_n$ (\lk{theorem.20.1.7}{Theorem\nobreakspace 20.1.7\null }).
Restriction to them identifies Segal presheaves on $\PastR[+]{n}$ with $\Seg(\Theta_n)$ (\lk{theorem.20.1.18}{Theorem\nobreakspace 20.1.18\null }).

\begin{definition}[Hyperplane diagrams]
\label{def:exit-hyperplane-diagrams}
Let $n\geq1$, let $m\geq0$, let $t=(t_1<\cdots<t_m)$ be a strictly increasing tuple of real numbers, and let $Y_1,\ldots,Y_m$ be stratifications of $\R^{n-1}$.
Identify $\{t_r\}\times\R^{n-1}$ with $\R^{n-1}$ via $(x_2,\ldots,x_n)$.
The \emph{hyperplane diagram} $[m]_t(Y_1,\ldots,Y_m)$ is the stratification of $\R^n$ with the following strata:
\begin{enumerate}[label=\textup{(\arabic*)}]
  \item\ilb{item:exit-hyperplane-diagrams-complementary-regions-diagram} the $m+1$ connected components of $\R^n\setminus\bigcup_{r=1}^m\{x_1=t_r\}$;
  \item\ilb{item:exit-hyperplane-diagrams-strata-distinguished-hyperplanes} the sets $\{t_r\}\times S$, for $1\leq r\leq m$ and $S$ a stratum of $Y_r$.
\end{enumerate}
For $m=0$, $[0]()$ is unstratified $\R^n$.
For $n=1$, write $[m]_t()=[m]_t(\R^0,\ldots,\R^0)$.
\end{definition}

\begin{definition}[Grid diagrams]
\label{def:exit-grid-diagrams}
The \emph{grid diagrams} form the smallest class of stratifications of the Euclidean spaces $\R^n$ ($n\geq0$) containing the unique stratification of $\R^0$ and containing $[m]_t(Y_1,\ldots,Y_m)$ (\lk{definition.20.1.1}{Definition\nobreakspace 20.1.1\null }) whenever $n\geq1$, $m\geq0$, $t=(t_1<\cdots<t_m)$ in $\R$, and $Y_1,\ldots,Y_m$ are grid diagrams on $\R^{n-1}$.
\end{definition}

\begin{corollary}[Geometric globes are grid diagrams]
\label{cor:exit-globes-are-grids}
For every $0\leq j\leq n$, the geometric globe $\GlobeR{j}{n}$ (\lk{definition.13.7.3}{Definition\nobreakspace 13.7.3\null }) is a grid diagram.
\end{corollary}
\begin{proof}[prf:exit-globes-are-grids]
For $n=0$, $\GlobeR{0}{0}=\R^0$ is a grid diagram by \lk{definition.20.1.2}{Definition\nobreakspace 20.1.2\null }.
Assume $n\geq1$.
By \lk{definition.13.7.3}{Definition\nobreakspace 13.7.3\null }, $\GlobeR{0}{n}=[0]()$ and $\GlobeR{j}{n}=[1]_{(0)}(\GlobeR{j-1}{n-1})$ for $1\leq j\leq n$.
Hence $\GlobeR{j}{n}$ is a grid diagram by induction on $j$ (\lk{definition.20.1.2}{Definition\nobreakspace 20.1.2\null }).
\end{proof}

\begin{lemma}[Grid diagrams are pasting diagrams]
\label{lem:exit-grids-are-pasting-diagrams}
Let $n\geq0$ and let $Y$ be a grid diagram on $\R^n$ (\lk{definition.20.1.2}{Definition\nobreakspace 20.1.2\null }).
Then $Y\in\Past(\FlagR{n})$ (\lk{definition.13.6.2}{Definition\nobreakspace 13.6.2\null }), and for every $x\in\R^n$ the germ of $Y$ at $x$ is the translate by $x$ of the germ at the origin of $\GlobeR{j}{n}$ for some $0\leq j\leq n$.
\end{lemma}
\begin{proof}[prf:exit-grids-are-pasting-diagrams]
We induct on $n\geq0$.
For $n=0$, $\R^0=\GlobeR{0}{0}$ is the unique object of $\Past(\FlagR{0})$.
Now fix $n\geq1$, assume the lemma in dimension $n-1$, and let $Y=[m]_t(Y_1,\ldots,Y_m)$ with $t=(t_1<\cdots<t_m)$ and grid diagrams $Y_1,\ldots,Y_m\in\Past(\FlagR{n-1})$.
If $m=0$, then $Y=\GlobeR{0}{n}\in\Past(\FlagR{n})$ (\lk{corollary.20.1.3}{Corollary\nobreakspace 20.1.3\null }, \lk{section*.1521}{Proposition\nobreakspace 13.7.4\null \nobreakspace\textup{{\textup  {(i)}}\null }}), and every germ of $Y$ is unstratified.

Assume $m\geq1$.

\emph{Step~1: $Y$ has a compatible triangulation.}
Choose a common refinement of triangulations of $\R^{n-1}$ compatible with $Y_1,\ldots,Y_m$ (\lk{definition.11.2.11}{Definition\nobreakspace 11.2.11\null }, \lk{section*.1240}{Lemma\nobreakspace 11.1.13\null \nobreakspace\textup{{\textup  {(i)}}\null }}).
Triangulate its product with the triangulation of $\R$ with vertex set $\{t_1,\ldots,t_m\}\cup\Z$ (\lk{proposition.A.11.13}{Proposition\nobreakspace A.11.13\null }).
Every open simplex of the product triangulation lies in a single stratum of $Y$.

\emph{Step~2: the germs of $Y$ are translates of germs of globes.}
Let $x=(x_1,x')\in\R^n$.
\begin{enumerate}[label=\textup{(\arabic*)}]
  \item If $x_1\notin\{t_1,\ldots,t_m\}$, then the germ of $Y$ at $x$ is unstratified, the translate of the germ of $\GlobeR{0}{n}$.
  \item If $x_1=t_r$, choose a box around $x$ meeting only the $r$th hyperplane and translate $x$ to the origin.
  By the induction hypothesis, the germ of $Y_r$ at $x'$ is the lexicographic sign partition of the first $j$ coordinates of $\R^{n-1}$ for some $0\leq j\leq n-1$.
  Each open side of the hyperplane is a single stratum, so the germ of $Y$ at $x$ is the lexicographic sign partition of the first $j+1$ coordinates, namely the germ of $\GlobeR{j+1}{n}$ (\lk{definition.13.7.3}{Definition\nobreakspace 13.7.3\null }).
\end{enumerate}
By~\textup{(1)} and~\textup{(2)}, for every $x\in\R^n$ the germ of $Y$ at $x$ is the translate by $x$ of the germ at~$0$ of $\GlobeR{j}{n}$ for some $0\leq j\leq n$.

\emph{Step~3: $Y$ has a row chart and a basic chart at every point.}
Let $x\in\R^n$, let $j$ be as in Step~2, and write $x=(p,b)\in\R^j\times\R^{n-j}$.
Choose $\delta>0$ such that $Y$ and $\GlobeR{j}{n}+x$ induce the same partition on $W=x+(-\delta,\delta)^n$, and put $V=b+(-\delta,\delta)^{n-j}$.
The parts of this partition are convex, hence they are the local components of $Y$ in $W$ (\lk{definition.11.2.2}{Definition\nobreakspace 11.2.2\null }).
Write $\GlobeR{j}{j}=\Cone(L_j)$ with compact link $L_j$, where $L_0=\varnothing$ (\lk{section*.1523}{Proposition\nobreakspace 13.7.4\null \nobreakspace\textup{{\textup  {(iii)}}\null }}).
With the odd compression $\varrho\colon\R\xrightarrow{\cong}(-1,1)$ of \lk{notation.13.6.7}{Notation\nobreakspace 13.6.7\null }, define the PL homeomorphism
\[
  \psi\colon V\times\Cone(L_j)\xrightarrow{\;\cong\;}W,
  \qquad
  \psi(v,u)=\bigl(p+\delta\varrho^j(u),\,v\bigr).
\]
Since $\varrho$ preserves signs and $\GlobeR{j}{n}=\GlobeR{j}{j}\times\R^{n-j}$ (\lk{section*.1521}{Proposition\nobreakspace 13.7.4\null \nobreakspace\textup{{\textup  {(i)}}\null }}), $\psi$ maps the product strata onto the strata of $Y|_W$, and it maps $V\times\{0\}$ onto the stratum of $x$ in $W$.
It preserves the last $n-j$ coordinates, so it is a row chart of $Y$ at $x$ (\lk{definition.13.2.16}{Definition\nobreakspace 13.2.16\null }).
The composite of $\psi^{-1}$ with $(v,u)\mapsto(v-b,u)$ is a basic chart of $Y$ at $x$ (\lk{definition.11.2.25}{Definition\nobreakspace 11.2.25\null }).

\emph{Step~4: $Y\in\Past(\FlagR{n})$.}
The strata of $Y$ are connected, so the triangulation of Step~1 and the basic charts of Step~3 place $Y$ in $\PLStrat$ (\lk{lemma.11.3.11}{Lemma\nobreakspace 11.3.11\null }).
Thus $Y$ is a substratification of $\R^n$ with row charts at every point, hence flagged-stratified (\lk{corollary.13.4.44}{Corollary\nobreakspace 13.4.44\null }).
Let $R_0>0$ be a common end radius of $Y_1,\ldots,Y_m$, and choose $R>\max\{R_0,\abs{t_1},\ldots,\abs{t_m}\}$.
For every $\epsilon\in\{-1,1\}$, $Y$ is unstratified on $\{\epsilon x_1>R\}$, and for every $2\leq i\leq n$ it is invariant under translation in $x_i$ on $\{\epsilon x_i>R\}$.
Hence $R$ is an end radius of $Y$, and $Y\in\Past(\FlagR{n})$ (\lk{definition.13.6.2}{Definition\nobreakspace 13.6.2\null }).
\end{proof}

\begin{notation}[The category of grid diagrams]
\label{not:exit-grid-subcategory}
Let $n\geq0$.
Write $\Theta(\FlagR{n})\hookrightarrow\PastR[+]{n}$ for the replete full subcategory spanned by all objects in the path components of grid diagrams on $\R^n$ (\lk{definition.20.1.2}{Definition\nobreakspace 20.1.2\null }, \lk{lemma.20.1.4}{Lemma\nobreakspace 20.1.4\null }).
\end{notation}

\begin{proposition}[Moduli of hyperplane diagrams satisfy the wreath recursion]
\label{prop:exit-grid-wreath-recursion}
Let $n\geq0$.
\begin{enumerate}[label=\textup{(\roman*)}]
  \item\ilb{item:exit-grid-diagrams-cut-decomposition} \emph{Cut decomposition.}
  Every grid diagram on $\R^n$ is an iterated composite, along strong transverse cuts (\lk{definition.19.8.1}{Definition\nobreakspace 19.8.1\null }, \lk{lemma.19.8.9}{Lemma\nobreakspace 19.8.9\null }), of translates of geometric globes $\GlobeR{j}{n}$ ($0\leq j\leq n$).
  \item\ilb{item:exit-grid-diagrams-wreath-recursion} \emph{Wreath recursion.}
  For $n\geq1$, every $m\geq0$, every strictly increasing $t=(t_1<\cdots<t_m)$, and all grid diagrams $Y_1,\ldots,Y_m$ on $\R^{n-1}$,
  \[
    \mol\bigl([m]_t(Y_1,\ldots,Y_m)\bigr)
    \;\simeq\;
    [m](\mol Y_1,\ldots,\mol Y_m)\in\Theta_n=\Delta\wr\Theta_{n-1}.
  \]
  \item\ilb{item:exit-grid-wreath-surjective} \emph{Essential surjectivity.}
  Every object of $\Theta_n$ is equivalent to $\mol Y$ for some grid diagram $Y$ on $\R^n$.
\end{enumerate}
\end{proposition}
\begin{proof}[prf:exit-grid-wreath-recursion]
We first record two facts.
\begin{enumerate}[label=\textup{(\arabic*)}]
  \item For every $0\leq j\leq n$, $\mol(\GlobeR{j}{n})\simeq(\walkingid^{n-j})^*c_j$ by \lk{proposition.16.1.12}{Proposition\nobreakspace 16.1.12\null }.
  \item For every $Y\in\Past(\FlagR{n})$ and every $v\in\R^n$, the translate $Y+v$ is the pullback of $Y$ along the coordinatewise increasing PL homeomorphism $x\mapsto x-v$.
  Hence $Y+v$ lies in the path component of $Y$ in $\PastR{n}_0$ (\lk{corollary.17.4.4}{Corollary\nobreakspace 17.4.4\null } for $n\geq1$), and $\mol(Y+v)\simeq\mol Y$.
\end{enumerate}

Every grid diagram lies in $\Past(\FlagR{n})$ by \lk{lemma.20.1.4}{Lemma\nobreakspace 20.1.4\null }.
In Steps~1--2 we prove the following claim by induction on $n\geq0$.

\emph{Claim.}
For every grid diagram $Y$ on $\R^n$:
\begin{enumerate}[label=\textup{(\arabic*)}]
  \item $Y$ decomposes along strong transverse cuts, with halves and slabs that are grid diagrams, into translates of geometric globes;
  \item $\mol Y\in\Theta_n$;
  \item if $n\geq1$ and $Y=[m]_t(Y_1,\ldots,Y_m)$, then
  \[
    \mol\bigl([m]_t(Y_1,\ldots,Y_m)\bigr)
    \;\simeq\;
    [m](\mol Y_1,\ldots,\mol Y_m).
  \]
\end{enumerate}
For $n=0$, $\mol(\R^0)=c_0\in\Theta_0$.
Now fix $n\geq1$, assume the claim in dimension $n-1$, and let $Y=[m]_t(Y_1,\ldots,Y_m)$.
If $m=0$, then $Y=\GlobeR{0}{n}$ and $\mol Y\simeq(\walkingid^n)^*c_0=[0]()\in\Theta_n$ by~\textup{(1)}.

\emph{Step~1: for $m=1$, $\mol Y\simeq\Sigma(\mol Y_1)$.}
Let $Y=[1]_{(t_1)}(Y_1)$.
We induct on the strong transverse cut decomposition of $Y_1$ in dimension $n-1$ to prove simultaneously that $Y$ decomposes along strong transverse cuts, with halves and slabs that are grid diagrams, into translated globes and that $\mol Y\simeq\Sigma(\mol Y_1)$ (\lk{proposition.4.1.11}{Proposition\nobreakspace 4.1.11\null }, \lk{proposition.4.1.12}{Proposition\nobreakspace 4.1.12\null }).
\begin{enumerate}[label=\textup{(\arabic*)}]
  \item If $Y_1=\GlobeR{j-1}{n-1}+v$ ($1\leq j\leq n$, $v\in\R^{n-1}$), then $Y=\GlobeR{j}{n}+(t_1,v)$ is a translated globe, and~\textup{(1)}, \textup{(2)}, and \lk{proposition.4.1.11}{Proposition\nobreakspace 4.1.11\null } give
  \[
    \mol Y
    \simeq\mol\bigl(\GlobeR{j}{n}\bigr)
    \simeq(\walkingid^{n-j})^*c_j
    \simeq\Sigma\bigl((\walkingid^{(n-1)-(j-1)})^*c_{j-1}\bigr)
    \simeq\Sigma(\mol Y_1).
  \]
  \item Suppose $(a,\varepsilon)$ is a strong transverse cut of $Y_1$ in direction $x_{i+1}$ ($0\leq i<n-1$) splitting $Y_1$ into halves $Y_{1,-}$ and $Y_{1,+}$ with slab $Y_{1,0}$, where $Y_{1,-}$, $Y_{1,0}$, and $Y_{1,+}$ are grid diagrams.
  Then $Y=[1]_{(t_1)}(Y_1)$ is $x_{i+2}$-invariant on $\{\abs{x_{i+2}-a}<\varepsilon\}$.
  Hence $(a,\varepsilon)$ is a strong transverse cut of $Y$ in direction $x_{i+2}$ with halves $[1]_{(t_1)}(Y_{1,\pm})$ and slab $[1]_{(t_1)}(Y_{1,0})$, all of which are grid diagrams.
  By \lk{lemma.19.8.9}{Lemma\nobreakspace 19.8.9\null } in dimensions $n-1$ and $n$, the induction hypothesis, and \lk{proposition.4.1.11}{Proposition\nobreakspace 4.1.11\null },
  \[
    \mol Y
    \simeq\mol\bigl([1]_{(t_1)}(Y_{1,+})\bigr)\circ_{i+1}\mol\bigl([1]_{(t_1)}(Y_{1,-})\bigr)
    \simeq\Sigma(\mol Y_{1,+})\circ_{i+1}\Sigma(\mol Y_{1,-})
    \simeq\Sigma(\mol Y_1).
  \]
  Here the common $i$-face $R=\partial_i^+\mol Y_{1,-}\simeq\partial_i^-\mol Y_{1,+}$ lies in $\Theta_i$ by \lk{lemma.5.3.15}{Lemma\nobreakspace 5.3.15\null }, so $\Sigma(R)\in\Theta_{i+1}$.
  The face identification over $\Sigma(R)$ is contractibly unique because of the equivalences
  \[
    \Aut_{\Mol_{i+1}}\bigl(\Sigma(R)\bigr)\simeq\Aut_{\Theta_{i+1}}\bigl(\Sigma(R)\bigr)\simeq\ast
  \]
  given by \lk{section*.776}{Proposition\nobreakspace 7.3.15\null \nobreakspace\textup{{\textup  {(iii)}}\null }} and \lk{proposition.A.3.16}{Proposition\nobreakspace A.3.16\null }.
\end{enumerate}

\emph{Step~2: for $m\geq2$, $\mol Y\simeq[m](\mol Y_1,\ldots,\mol Y_m)$.}
Put $a=\tfrac12(t_1+t_2)$ and $\varepsilon=\tfrac14(t_2-t_1)>0$.
Then $(a,\varepsilon)$ is a strong transverse cut of $Y$ in direction~$x_1$ with lower half $[1]_{(t_1)}(Y_1)$, upper half $[m-1]_{(t_2,\ldots,t_m)}(Y_2,\ldots,Y_m)$, and slab $\GlobeR{0}{n}$ (\lk{corollary.20.1.3}{Corollary\nobreakspace 20.1.3\null }), all of which are grid diagrams.
Inducting on $m$ yields the cut decomposition of~\lk{section*.2409}{\textup{{\textup  {(i)}}\null }}.
By \lk{lemma.19.8.9}{Lemma\nobreakspace 19.8.9\null }, Step~1, \lk{section*.483}{Lemma\nobreakspace 5.3.8\null \nobreakspace\textup{{\textup  {(i)}}\null }}, and \lk{section*.776}{Proposition\nobreakspace 7.3.15\null \nobreakspace\textup{{\textup  {(iii)}}\null }}, we obtain the equivalences
\[
  \mol Y
  \;\simeq\;\Sigma(\mol Y_m)\circ_0\cdots\circ_0\Sigma(\mol Y_1)
  \;\simeq\;[m](\mol Y_1,\ldots,\mol Y_m)\in\Theta_n.
\]
This completes the induction for the claim and proves~\lk{section*.2409}{\textup{{\textup  {(i)}}\null }} and~\lk{section*.2410}{\textup{{\textup  {(ii)}}\null }}.

\emph{Step~3: every object of $\Theta_n$ is equivalent to $\mol Y$ for some grid diagram $Y$.}
We induct on $n\geq0$.
For $n=0$, the unique object of $\Theta_0=\{c_0\}$ is $\mol(\R^0)$.
Now let $n\geq1$ and let $T=[m](T_1,\ldots,T_m)\in\Theta_n$.
By the induction hypothesis, for every $1\leq r\leq m$ there exists a grid diagram $Y_r$ on $\R^{n-1}$ with $\mol Y_r\simeq T_r$.
By Steps~1--2,
\[
  \mol\bigl([m]_{(1,\ldots,m)}(Y_1,\ldots,Y_m)\bigr)\;\simeq\;T,
\]
proving~\lk{section*.2411}{\textup{{\textup  {(iii)}}\null }}.
\end{proof}

\begin{theorem}[$\Theta_n$ is the category of grid diagrams]
\label{thm:exit-grid-diagrams}
Let $n\geq0$.
The Escape Moduli equivalence $\mol\colon\PastR[+]{n}\xrightarrow{\simeq}\Mol_n^+$ (\lk{theorem.19.7.2}{Theorem\nobreakspace 19.7.2\null }) restricts to an equivalence of $\infty$-categories
\[
  \mol\colon\Theta(\FlagR{n})\xrightarrow{\;\simeq\;}\Theta_n
\]
(\lk{notation.20.1.5}{Notation\nobreakspace 20.1.5\null }), and a morphism $f$ of $\Theta(\FlagR{n})$ is active (respectively inert) if and only if $\mol f$ is active (respectively inert) in $\Theta_n$.
\end{theorem}
\begin{proof}[prf:exit-grid-diagrams]
Under $\mol\colon\PastR[+]{n}\xrightarrow{\simeq}\Mol_n^+$ (\lk{theorem.19.7.2}{Theorem\nobreakspace 19.7.2\null }), \lk{proposition.20.1.6}{Proposition\nobreakspace 20.1.6\null }\lk{section*.2410}{\textup{{\textup  {(ii)}}\null }}--\lk{section*.2411}{\textup{{\textup  {(iii)}}\null }} identifies the replete full subcategory $\Theta(\FlagR{n})\hookrightarrow\PastR[+]{n}$ with the replete full subcategory $\Theta_n\hookrightarrow\Mol_n^+$ (\lk{section*.776}{Proposition\nobreakspace 7.3.15\null \nobreakspace\textup{{\textup  {(iii)}}\null }}).
By \lk{theorem.19.7.2}{Theorem\nobreakspace 19.7.2\null }, $\mol$ preserves and reflects active and inert morphisms.
By \lk{section*.776}{Proposition\nobreakspace 7.3.15\null \nobreakspace\textup{{\textup  {(iii)}}\null }}, so does the inclusion $\Theta_n\hookrightarrow\Mol_n^+$.
Hence the restriction $\mol\colon\Theta(\FlagR{n})\xrightarrow{\simeq}\Theta_n$ preserves and reflects active and inert morphisms.
\end{proof}

\begin{remark}[Path components of grid diagrams are contractible]
\label{rem:exit-grid-rigidity}
Every path component of $\PastR{n}_0$ containing a grid diagram $Y$ is contractible: $\mol Y\simeq\Free(\Gen(\mol Y))$ (\lk{notation.2.6.4}{Notation\nobreakspace 2.6.4\null }) lies in $\Theta_n$ (\lk{proposition.20.1.6}{Proposition\nobreakspace 20.1.6\null }) and is therefore gaunt (\lk{proposition.A.3.18}{Proposition\nobreakspace A.3.18\null }), so the identity labels $\mol Y$ in the pasting computad $\Gen(\mol Y)$ (\lk{definition.6.1.1}{Definition\nobreakspace 6.1.1\null }, \lk{section*.586}{Definition\nobreakspace 6.3.1\null \nobreakspace\textup{{\textup  {(2)}}\null }}), and \lk{corollary.16.2.3}{Corollary\nobreakspace 16.2.3\null } applies.
\end{remark}

\begin{corollary}[Mapping spaces into grid diagrams]
\label{cor:exit-grid-mapping-spaces}
Let $n\geq0$, let $X\in\PastR[+]{n}$, and let $Y\in\Theta(\FlagR{n})$ be a grid diagram (\lk{notation.20.1.5}{Notation\nobreakspace 20.1.5\null }).
Then the map induced by $\mol$ (\lk{theorem.19.7.2}{Theorem\nobreakspace 19.7.2\null }) and realization $\rho_n\colon\Mol_n^+\to\Catn{n}$ (\lk{construction.7.1.44}{Construction\nobreakspace 7.1.44\null }, \lk{convention.7.1.47}{Convention\nobreakspace 7.1.47\null }) is an equivalence of spaces:
\[
  \Map_{\PastR[+]{n}}(X,Y)\xrightarrow{\;\simeq\;}\Map_{\Catn{n}}(\mol X,\mol Y).
\]
\end{corollary}
\begin{proof}[prf:exit-grid-mapping-spaces]
By \lk{theorem.20.1.7}{Theorem\nobreakspace 20.1.7\null }, the molecule $\mol Y$ is globular.
Hence \lk{theorem.19.7.2}{Theorem\nobreakspace 19.7.2\null } and \lk{section*.775}{Proposition\nobreakspace 7.3.15\null \nobreakspace\textup{{\textup  {(ii)}}\null }} give the equivalences
\[
  \Map_{\PastR[+]{n}}(X,Y)\xrightarrow{\;\simeq\;}\Map_{\Mol_n^+}(\mol X,\mol Y)\xrightarrow{\;\simeq\;}\Map_{\Catn{n}}(\mol X,\mol Y). \qedhere
\]
\end{proof}

\begin{corollary}[Escaping pasting diagrams in dimension one form $\Delta$]
\label{cor:exit-escape-dim-one}
For $n=1$, every $Y\in\Past(\FlagR{1})$ is the grid diagram $[m]_t()$ whose $0$-strata are the points of a finite set $S=\{t_1<\cdots<t_m\}\subset\R$, and $\mol$ is an equivalence of $\infty$-categories
\[
  \mol\colon\PastR[+]{1}=\Theta(\FlagR{1})\xrightarrow{\;\simeq\;}\Theta_1=\Delta
\]
sending $[m]_t()$ to $\pi_0(\R\setminus S)\cong[m]$.
\end{corollary}
\begin{proof}[prf:exit-escape-dim-one]
Every $Y\in\Past(\FlagR{1})$ has finitely many $0$-strata $t_1<\cdots<t_m$ separating $m+1$ open intervals (\lk{section*.2054}{Proposition\nobreakspace 16.4.1\null \nobreakspace\textup{{\textup  {(ii)}}\null }}, \lk{example.16.1.8}{Example\nobreakspace 16.1.8\null }), hence equals the grid diagram $[m]_t()$.
Because $\PastR{1}_0\xrightarrow{\simeq}\PastR[+]{1}_0$ (\lk{theorem.19.6.1}{Theorem\nobreakspace 19.6.1\null }), we have $\PastR[+]{1}=\Theta(\FlagR{1})$.
Hence \lk{theorem.20.1.7}{Theorem\nobreakspace 20.1.7\null } and \lk{section*.776}{Proposition\nobreakspace 7.3.15\null \nobreakspace\textup{{\textup  {(iii)}}\null }} give $\mol\colon\PastR[+]{1}\xrightarrow{\simeq}\Theta_1=\Delta$ sending $[m]_t()$ to $[m]\cong\pi_0(\R\setminus S)$.
\end{proof}

The equivalence of \lk{corollary.20.1.10}{Corollary\nobreakspace 20.1.10\null } is computed by following points of a family to their limits in $[-\infty,+\infty]$.

\begin{lemma}[Point graphs and ancestry maps are well defined, monotone, and functorial]
\label{lem:exit-ancestry-maps-well-defined}
Let $k,p\geq0$ and let $E\in\Past^+(\FlagR{1}\times\DSt{k}\times\Delta^p)$.
\begin{enumerate}[label=\textup{(\roman*)}]
  \item\ilb{item:exit-endpoint-ancestry-ordered-point-graphs-directed-rows}
    For every $0\leq j\leq k$, the $0$-strata of $E$ over $\Row_j^k\times\Delta^p$ are the graphs of strictly ordered locally finite PL functions $q_1^j<\cdots<q_{m_j}^j\colon\Row_j^k\times\Delta^p\to\R$; put $q_0^j=-\infty$ and $q_{m_j+1}^j=+\infty$.
  \item\ilb{item:exit-ancestry-limits-exist}
    For all $0\leq i\leq j\leq k$ and every $0\leq r\leq m_j+1$, there exists a unique index $s\in\{0,1,\ldots,m_i+1\}$ such that, for every $x_0\in\Row_i^k\times\Delta^p$,
    \[
      \plainlim_{\substack{x\to x_0\\x\in\Row_j^k\times\Delta^p}}q_r^j(x)\;=\;q_s^i(x_0)\qquad\text{in }[-\infty,+\infty].
    \]
    For $i=j$, the point $x=x_0$ is included in the limit, which is then the value $q_r^j(x_0)$.
  \item\ilb{item:exit-ancestry-monotone-functorial}
    Setting $a_{ij}(r)=s$ defines an endpoint-preserving monotone map $a_{ij}\colon\{0,1,\ldots,m_j+1\}\to\{0,1,\ldots,m_i+1\}$ satisfying $a_{ii}=\id$ and $a_{ij}\circ a_{jl}=a_{il}$ for all $0\leq i\leq j\leq l\leq k$.
\end{enumerate}
\end{lemma}
\begin{proof}[prf:exit-ancestry-maps-well-defined]
\emph{Step~1: the $0$-strata are graphs of ordered PL functions.}
By \lk{section*.2258}{Theorem\nobreakspace 18.2.5\null \nobreakspace\textup{{\textup  {(iii)}}\null }} and \lk{proposition.16.4.1}{Proposition\nobreakspace 16.4.1\null }, the $0$-strata of $E$ over $\Row_j^k\times\Delta^p$ are the graphs of strictly ordered locally finite PL functions $q_1^j<\cdots<q_{m_j}^j\colon\Row_j^k\times\Delta^p\to\R$.
This proves~\lk{section*.2416}{\textup{{\textup  {(i)}}\null }}.

\emph{Step~2: $a_{ij}$ is well defined, endpoint-preserving, and monotone.}
For $r=0$ and $r=m_j+1$, the constant functions $q_0^j=-\infty$ and $q_{m_j+1}^j=+\infty$ have limits $q_0^i(x_0)=-\infty$ and $q_{m_i+1}^i(x_0)=+\infty$, giving $s=0$ and $s=m_i+1$.
Now let $0\leq i\leq j\leq k$, let $1\leq r\leq m_j$, and let $x_0\in\Row_i^k\times\Delta^p$.
In $[-\infty,+\infty]$, the full cluster set of $q_r^j$ at $x_0$ along $\Row_j^k\times\Delta^p$ is connected, as it is the nested intersection of closures of images of connected neighbourhoods in $\Row_j^k\times\Delta^p$.
Closedness of $E^{\leq0}$ (\lk{lemma.13.4.46}{Lemma\nobreakspace 13.4.46\null }) confines this cluster set to the finite set $\{q_0^i(x_0),q_1^i(x_0),\ldots,q_{m_i+1}^i(x_0)\}$, so it is a singleton $\{\ell(x_0)\}$ with $\ell(x_0)=q_s^i(x_0)$ for a unique index $s\in\{0,1,\ldots,m_i+1\}$.

Choose an open neighbourhood $I$ of $\ell(x_0)$ in $[-\infty,+\infty]$ (a bounded open interval if $1\leq s\leq m_i$, or a one-sided neighbourhood of $\pm\infty$ if $s\in\{0,m_i+1\}$) whose closure $\overline I$ is disjoint from $\{q_{s'}^i(x_0):s'\neq s\}$.
Because the full cluster set of $q_r^j$ at $x_0$ is $\{\ell(x_0)\}$, there exists an open neighbourhood $V$ of $x_0$ in $\DSt{k}\times\Delta^p$ such that $q_r^j(x)\in I$ for every $x\in V\cap(\Row_j^k\times\Delta^p)$.
Shrinking $V$ by continuity of the pairwise disjoint graphs $q_0^i<\cdots<q_{m_i+1}^i$, we may assume that $q_{s'}^i(x')\notin\overline I$ for every $x'\in V\cap(\Row_i^k\times\Delta^p)$ and every $s'\neq s$.
Then for every $x'\in V\cap(\Row_i^k\times\Delta^p)$, the limit of $q_r^j$ at $x'$ lies in $\overline I$ and therefore equals $q_s^i(x')$.
Hence the index $s$ is locally constant in $x_0$.
Since $\Row_i^k\times\Delta^p$ is connected, $s$ is independent of $x_0$, proving~\lk{section*.2417}{\textup{{\textup  {(ii)}}\null }}.
If $r\leq r'$, then $q_r^j\leq q_{r'}^j$, so $q_{a_{ij}(r)}^i(x_0)\leq q_{a_{ij}(r')}^i(x_0)$ and therefore $a_{ij}(r)\leq a_{ij}(r')$.
Thus $a_{ij}$ is endpoint-preserving and monotone, with $a_{ii}=\id$.

\emph{Step~3: $a_{ij}\circ a_{jl}=a_{il}$ for $0\leq i\leq j\leq l\leq k$.}
Let $x_0\in\Row_i^k\times\Delta^p$, let $0\leq r\leq m_l+1$, and put $s=a_{jl}(r)$ and $u=a_{ij}(s)$.
Let $V\subseteq\DSt{k}\times\Delta^p$ be an open neighbourhood of $x_0$ and $U\subseteq[-\infty,+\infty]$ an open neighbourhood of $q_u^i(x_0)$.
Since $q_u^i(x_0)=\plainlim_{x\to x_0}q_s^j(x)$, there exists $x\in V\cap(\Row_j^k\times\Delta^p)$ with $q_s^j(x)\in U$.
Since $q_s^j(x)=\plainlim_{y\to x}q_r^l(y)$ and $V$ is a neighbourhood of $x$, there exists $y\in V\cap(\Row_l^k\times\Delta^p)$ with $q_r^l(y)\in U$.
Hence $q_u^i(x_0)$ lies in the cluster set of $q_r^l$ at $x_0$, so $a_{il}(r)=u$ by Step~2.
This proves~\lk{section*.2418}{\textup{{\textup  {(iii)}}\null }}.
\end{proof}

\begin{construction}[Endpoint ancestry]
\label{con:exit-endpoint-ancestry}
Let $k,p\geq0$ and let $E\in\Past^+(\FlagR{1}\times\DSt{k}\times\Delta^p)$.
Keep the ordered point graphs $q_0^j<\cdots<q_{m_j+1}^j$ of \lk{lemma.20.1.11}{Lemma\nobreakspace 20.1.11\null }.
\begin{enumerate}[label=\textup{(\arabic*)}]
  \item\ilb{item:exit-endpoint-ancestry-maps}
    For all $0\leq i\leq j\leq k$, the \emph{ancestry map} $a_{ij}\colon\{0,1,\ldots,m_j+1\}\to\{0,1,\ldots,m_i+1\}$ is the endpoint-preserving monotone map of \lk{lemma.20.1.11}{Lemma\nobreakspace 20.1.11\null }\lk{section*.2417}{\textup{{\textup  {(ii)}}\null }}--\lk{section*.2418}{\textup{{\textup  {(iii)}}\null }}.
  \item\ilb{item:exit-endpoint-ancestry-interval-dual-ordinal-maps}
    Under the interval-duality bijection
    \[
      \Delta\bigl([m_i],[m_j]\bigr)\;\cong\;\Delta_+^{\mathrm{ep}}\bigl(\{0,1,\ldots,m_j+1\},\{0,1,\ldots,m_i+1\}\bigr)
    \]
    between monotone maps $[m_i]\to[m_j]$ and endpoint-preserving monotone maps $\{0,1,\ldots,m_j+1\}\to\{0,1,\ldots,m_i+1\}$, let $f_{ij}\colon[m_i]\to[m_j]$ be the monotone map dual to $a_{ij}$, given explicitly by
    \[
      f_{ij}(u)=\max\bigl\{r\in\{0,1,\ldots,m_j\}:a_{ij}(r)\leq u\bigr\}
      \qquad\bigl(u\in[m_i]\bigr).
    \]
  \item\ilb{item:exit-endpoint-ancestry-simplicial-map}
    The \emph{endpoint-ancestry map}
    \[
      \widetilde\alpha\colon\Past^+(\FlagR{1}\times\DSt{\bullet}\times\Delta^\bullet)\longrightarrow N\Delta,
    \]
    where $N\Delta$ is constant in the external degree $p$, sends $E$ in bidegree $(k,p)$ to the $k$-simplex $[m_0]\xrightarrow{f_{01}}\cdots\xrightarrow{f_{k-1,k}}[m_k]$ of $N\Delta$.
\end{enumerate}
\end{construction}

\begin{proposition}[Endpoint ancestry computes the moduli equivalence in dimension one]
\label{prop:exit-ancestry-is-mol}
The endpoint-ancestry map $\widetilde\alpha$ of \lk{construction.20.1.12}{Construction\nobreakspace 20.1.12\null } is a strict map of bisimplicial sets.
Its external realization $\alpha\colon\PastR[+]{1}\to N\Delta$ (\lk{definition.13.9.5}{Definition\nobreakspace 13.9.5\null }) is equivalent to the moduli equivalence $\mol\colon\PastR[+]{1}\xrightarrow{\simeq}\Delta$ (\lk{corollary.20.1.10}{Corollary\nobreakspace 20.1.10\null }).
\end{proposition}
\begin{proof}[prf:exit-ancestry-is-mol]
\emph{Step~1: $\widetilde\alpha$ is a strict map of bisimplicial sets.}
Let $E\in\Past^+(\FlagR{1}\times\DSt{k}\times\Delta^p)$, and keep the notation of \lk{construction.20.1.12}{Construction\nobreakspace 20.1.12\null }.
Since $a_{ij}$ is monotone and preserves endpoints, the definition of $f_{ij}$ as a maximum means that for all $0\leq i\leq j\leq k$, $u\in[m_i]$, and $0\leq r\leq m_j+1$,
\begin{equation}
\label{eq:exit-ancestry-duality}
  r\leq f_{ij}(u)\iff a_{ij}(r)\leq u.
\end{equation}
For $0\leq i\leq j\leq l\leq k$ and $0\leq r\leq m_l$, \lk{equation.20.1}{Equation\nobreakspace 20.1\null } and \lk{section*.2418}{Lemma\nobreakspace 20.1.11\null \nobreakspace\textup{{\textup  {(iii)}}\null }} give the equivalences
\[
  r\leq f_{jl}\bigl(f_{ij}(u)\bigr)
  \iff a_{jl}(r)\leq f_{ij}(u)
  \iff a_{il}(r)=a_{ij}\bigl(a_{jl}(r)\bigr)\leq u
  \iff r\leq f_{il}(u).
\]
Hence $f_{jl}\circ f_{ij}=f_{il}$, and $f_{ii}=\id$ because $a_{ii}=\id$.

Let $\tau\colon[k']\to[k]$ and $\sigma\colon[p']\to[p]$ be monotone maps, and put $g=\abs{\tau}\times\abs{\sigma}$.
Since $g$ maps the row of index $j$ into the row of index $\tau(j)$ (\lk{lemma.11.4.9}{Lemma\nobreakspace 11.4.9\null }), the point graphs of the base change $g^*E$ (\lk{construction.13.9.2}{Construction\nobreakspace 13.9.2\null }) over the row of index $j$ are the functions $q_r^{\tau(j)}\circ g$.
By continuity of $g$ and \lk{section*.2417}{Lemma\nobreakspace 20.1.11\null \nobreakspace\textup{{\textup  {(ii)}}\null }}, the ancestry maps of $g^*E$ are the maps $a_{\tau(i),\tau(j)}$.
Hence $\widetilde\alpha(g^*E)$ is the chain with composites $f_{\tau(i),\tau(j)}$, which is $\tau^*\widetilde\alpha(E)$ and does not depend on $\sigma$.

\emph{Step~2: $\alpha$ and $\mol$ differ by a functor $F\colon\Delta\to\Delta$ with $F([a])=[a]$.}
Since $\Delta$ is gaunt, $N\Delta$ is a complete Segal space with discrete levels.
Maps of simplicial spaces into $N\Delta$ are therefore determined by their effect on the sets of path components of the levels.
By \lk{corollary.20.1.10}{Corollary\nobreakspace 20.1.10\null }, $\pi_0\mol\colon\pi_0\PastR[+]{1}\to N\Delta$ is an isomorphism of simplicial sets.
Let $F\colon\Delta\to\Delta$ be the functor with nerve $\pi_0\alpha\circ(\pi_0\mol)^{-1}$.
Then $\alpha\simeq\mol$ if and only if $F=\id_\Delta$.
Both $\alpha$ and $\mol$ send the grid diagram $Y_a$ with $0$-strata $1,\ldots,a$ to $[a]$, so $F([a])=[a]$ for every $a\geq0$.

Fix $a\geq0$ and $0\leq s\leq a$, and let $v_s\colon[0]\inertto[a]$ be the map $0\mapsto s$.
In Steps~3--4 we construct a zoom $Z$ into $Y_a$ with $\mol(Z)=v_s$ and $\alpha(Z)=v_s$.

\emph{Step~3: a zoom $Z$ with $\mol(Z)=v_s$.}
Since $Y_a$ has no $0$-stratum in $(s,s+1)$, the pair $(s+\tfrac12,\tfrac12)$ is a strong transverse cut of $Y_a$ in direction $x_1$ (\lk{definition.19.8.1}{Definition\nobreakspace 19.8.1\null }).
Let $B_0\boxin B_\pm\boxin D$ be its boxes (\lk{construction.19.8.2}{Construction\nobreakspace 19.8.2\null }), so that $B_0=[s+\tfrac38,s+\tfrac58]$.
These boxes are collared in $Y_a$ (\lk{section*.2390}{Lemma\nobreakspace 19.8.3\null \nobreakspace\textup{{\textup  {(i)}}\null }}).
Choose an increasing admissible PL flag chart $\chi\colon\R\xrightarrow{\cong}\operatorname{int}(B_0)$ of $Y_a$ (\lk{section*.2376}{Lemma\nobreakspace 19.5.8\null \nobreakspace\textup{{\textup  {(i)}}\null }}) and a zoom parameter $\varphi\in\mathcal Z_1(\chi)_0$ (\lk{section*.2273}{Lemma\nobreakspace 18.3.9\null \nobreakspace\textup{{\textup  {(ii)}}\null }}), and put $Z=Z(\chi,\varphi)\colon\GlobeR{0}{1}\inertto Y_a$.
By \lk{section*.2381}{Proposition\nobreakspace 19.6.2\null \nobreakspace\textup{{\textup  {(ii)}}\null }}, $Z$ corresponds to the box zoom $\BZoom_{Y_a,B_0}$, which is the diagonal of the cut cocone of $(Y_a,s+\tfrac12,\tfrac12)$ (\lk{definition.17.4.2}{Definition\nobreakspace 17.4.2\null }, \lk{definition.19.8.5}{Definition\nobreakspace 19.8.5\null }).
The half-space diagrams $Y_-$ and $Y_+$ have $s$ and $a-s$ strata of dimension~$0$, so $\mol Y_-=[s]$ and $\mol Y_+=[a-s]$ (\lk{corollary.20.1.10}{Corollary\nobreakspace 20.1.10\null }).
By \lk{section*.2402}{Lemma\nobreakspace 19.8.9\null \nobreakspace\textup{{\textup  {(i)}}\null }} and \lk{section*.51}{Proposition\nobreakspace 1.1.21\null \nobreakspace\textup{{\textup  {(ii)}}\null }}, $\mol$ maps the diagonal to the inclusion of the common vertex of $[s]\amalg_{[0]}[a-s]=[a]$, which is $v_s$.

\emph{Step~4: $\alpha(Z)=v_s$.}
Over $t=0$, the zoom $Z$ has no $0$-strata, and over $t\in(0,1]$ its $0$-strata are the graphs of $t\mapsto\varphi_t^{-1}(r)$ for $1\leq r\leq a$ (\lk{construction.18.3.3}{Construction\nobreakspace 18.3.3\null }).
For every $M>0$, $\varphi_t$ agrees with $\chi$ on $[-M,M]$ for all sufficiently small $t$ (\lk{section*.2265}{Definition\nobreakspace 18.3.2\null \nobreakspace\textup{{\textup  {(1)}}\null }}), so $s<\varphi_t(-M)<\varphi_t(M)<s+1$.
Hence $\varphi_t^{-1}(r)<-M$ for $1\leq r\leq s$, and $\varphi_t^{-1}(r)>M$ for $s<r\leq a$.
The ancestry map of $Z$ is therefore given by $a_{01}(r)=0$ for $0\leq r\leq s$ and $a_{01}(r)=1$ for $s<r\leq a+1$.
By \lk{equation.20.1}{Equation\nobreakspace 20.1\null }, $f_{01}(0)=s$, so $\alpha(Z)=v_s$.

\emph{Step~5: $F=\id_\Delta$.}
By Steps~3 and~4, $F(v_s)=v_s$ for all $0\leq s\leq a$.
For every $f\colon[a]\to[b]$ in $\Delta$ and every $s\in[a]$, we obtain $F(f)\circ v_s=F(f\circ v_s)=F(v_{f(s)})=v_{f(s)}$, so $F(f)(s)=f(s)$.
Hence $F=\id_\Delta$, and $\alpha\simeq\mol$ by Step~2.
\end{proof}

\begin{remark}[Generators of $\Delta$ as point dynamics]
\label{rem:exit-ancestry-generators}
Let $E\in\Past^+(\FlagR{1}\times\DSt{1})$, with $\widetilde\alpha(E)=f_{01}\colon[m_0]\to[m_1]$ (\lk{construction.20.1.12}{Construction\nobreakspace 20.1.12\null }).
The dual map $a_{01}$ follows the $m_1$ points over $\Row_1^1$ to their limits over $\Row_0^1$.
In this direction, the generators of $\Delta$ describe the motion of the points as follows.
\begin{enumerate}[label=\textup{(\arabic*)}]
  \item\ilb{item:exit-ancestry-generators-inner-cofaces-merge-points} If $f_{01}$ is an inner coface, then two neighbouring points merge.
  \item\ilb{item:exit-ancestry-generators-codegeneracies-create-points} If $f_{01}$ is a codegeneracy, then one point over $\Row_0^1$ is created: it is not the limit of a point over $\Row_1^1$.
  \item\ilb{item:exit-ancestry-generators-outer-cofaces-describe-escaping-endpoints} If $f_{01}$ is an outer coface, then the first point escapes to $-\infty$ or the last point escapes to $+\infty$.
  The map $f_{01}$ of a zoom into an open interval is a composite of outer cofaces, and the points outside the interval escape to $\pm\infty$.
\end{enumerate}
\end{remark}

\begin{remark}[Grid diagrams in the literature]
\label{rem:exit-grid-literature}
The recursion of \lk{definition.20.1.2}{Definition\nobreakspace 20.1.2\null } is the geometric counterpart of Berger's wreath recursion $\Theta_n=\Delta\wr\Theta_{n-1}$ (\lk{proposition.A.3.15}{Proposition\nobreakspace A.3.15\null }), and grid diagrams are the flagged-stratified PL counterpart of Joyal's disks.
Ayala, Francis, and Rozenblyum propose a cellular realization of $\Theta_n^{\op}$ inside vari-framed disks, restricting the stated full faithfulness to $n<3$ in the corrected version \cite[{arXiv:1504.04007v7, Theorem~3.59 and Section~6}]{AFR18a}.
By contrast, \lk{theorem.20.1.7}{Theorem\nobreakspace 20.1.7\null } shows that grid diagrams realize $\Theta_n$ fully faithfully inside escaping pasting diagrams in every dimension $n\geq0$.
Up to equivalence, compact pasting families represent the active morphisms, and zooms represent the inert morphisms.
\end{remark}

\begin{definition}[Segal presheaves on escaping pasting diagrams]
\label{def:exit-segal-presheaves}
Let $n\geq0$.
A presheaf $F\in\PSh(\PastR[+]{n})$ is a \emph{Segal presheaf} if, for every $Y\in\PastR{n}_0$, every $0\leq i<n$, and every strong transverse cut $(c,\varepsilon)$ of $Y$ in direction $x_{i+1}$ (\lk{definition.19.8.1}{Definition\nobreakspace 19.8.1\null }), the cut cocone $Y_-\leftarrow Y_0\rightarrow Y_+$ over $Y$ (\lk{definition.19.8.5}{Definition\nobreakspace 19.8.5\null }), with halves $Y_\pm$ and slab $Y_0$, induces an equivalence
\[
  F(Y)\xrightarrow{\;\simeq\;}F(Y_-)\mathop{\times}_{F(Y_0)}F(Y_+).
\]
Write $\Seg(\PastR[+]{n})\hookrightarrow\PSh(\PastR[+]{n})$ for the full subcategory of Segal presheaves.
\end{definition}

\begin{lemma}[The moduli equivalence identifies Segal presheaves]
\label{lem:exit-segal-transfer}
Let $n\geq0$.
Pullback along the Escape Moduli equivalence $\mol\colon\PastR[+]{n}\xrightarrow{\simeq}\Mol_n^+$ (\lk{theorem.19.7.2}{Theorem\nobreakspace 19.7.2\null }) restricts to an equivalence of $\infty$-categories
\[
  \mol^*\colon\Seg(\Mol_n^+)\xrightarrow{\;\simeq\;}\Seg\bigl(\PastR[+]{n}\bigr)
\]
(\lk{definition.7.4.2}{Definition\nobreakspace 7.4.2\null }, \lk{definition.20.1.16}{Definition\nobreakspace 20.1.16\null }).
\end{lemma}
\begin{proof}[prf:exit-segal-transfer]
By \lk{definition.7.4.2}{Definition\nobreakspace 7.4.2\null }, a presheaf $G\in\PSh(\Mol_n^+)$ lies in $\Seg(\Mol_n^+)$ if and only if $G$ sends every binary composite cocone in $\Mol_n^+$ to a pullback square in $\Spa$.
By \lk{lemma.19.8.9}{Lemma\nobreakspace 19.8.9\null }, the images under $\mol\colon\PastR[+]{n}\xrightarrow{\simeq}\Mol_n^+$ (\lk{theorem.19.7.2}{Theorem\nobreakspace 19.7.2\null }) of strong transverse cut cocones are exactly the binary composite cocones of $\Mol_n^+$ up to equivalence.
Hence $G\in\Seg(\Mol_n^+)$ if and only if $\mol^*G\in\Seg(\PastR[+]{n})$ (\lk{definition.20.1.16}{Definition\nobreakspace 20.1.16\null }).
Since $\mol$ is an equivalence, its pullback restricts to the asserted equivalence of Segal-presheaf categories.
\end{proof}

\begin{theorem}[The Geometric Nerve Theorem]
\label{thm:exit-cuts-nerve}
Let $n\geq0$, and let $\iota\colon\Theta(\FlagR{n})\hookrightarrow\PastR[+]{n}$ be the full inclusion (\lk{notation.20.1.5}{Notation\nobreakspace 20.1.5\null }).
Let $\mol_\Theta\colon\Theta(\FlagR{n})\xrightarrow{\simeq}\Theta_n$ be the grid equivalence (\lk{theorem.20.1.7}{Theorem\nobreakspace 20.1.7\null }).
Restriction to grid diagrams, transported along $\mol_\Theta$, is an equivalence of $\infty$-categories whose inverse is right Kan extension:
\[
  (\mol_\Theta^*)^{-1}\iota^*\colon
  \Seg\bigl(\PastR[+]{n}\bigr)\;\rightleftarrows\;\Seg(\Theta_n)
  \colon\Ran_\iota\mol_\Theta^*.
\]
\end{theorem}
\begin{proof}[prf:exit-cuts-nerve]
By \lk{theorem.7.4.7}{Theorem\nobreakspace 7.4.7\null } and \lk{section*.526}{Theorem\nobreakspace 5.4.1\null \nobreakspace\textup{{\textup  {(ii)}}\null }}, restriction $\iota_{\Theta}^*\colon\Seg(\Mol_n^+)\to\Seg(\Theta_n)$ along $\iota_\Theta\colon\Theta_n\hookrightarrow\Mol_n^+$ is an equivalence, and its inverse is right Kan extension (\lk{corollary.8.8.23}{Corollary\nobreakspace 8.8.23\null }).
Let $\Seg(\Theta(\FlagR{n}))$ be the essential image of $\Seg(\Theta_n)$ under the presheaf equivalence $\mol_\Theta^*$.
Precomposition along the inclusions and equivalences gives the natural equivalence $\iota^*\mol^*\simeq\mol_\Theta^*\iota_\Theta^*$ on presheaves.
Thus $\iota^*$ restricts to a functor between the Segal corners of the square
\[
  \dg{185}{179.23248pt}{30.07428pt}{28.2692pt}
\]
The left vertical arrow is an equivalence by \lk{lemma.20.1.17}{Lemma\nobreakspace 20.1.17\null }, and the right vertical arrow is an equivalence by the definition of the geometric grid corner.
Hence the bottom restriction is an equivalence.

Passing to right adjoints in the precomposition equivalence on presheaves gives
\[
  \Ran_\iota\mol_\Theta^*
  \simeq
  \mol^*\Ran_{\iota_\Theta}.
\]
The right-hand side takes Segal presheaves to Segal presheaves by \lk{corollary.8.8.23}{Corollary\nobreakspace 8.8.23\null } and \lk{lemma.20.1.17}{Lemma\nobreakspace 20.1.17\null }.
Thus the ambient adjunction restricts to the stated adjoint equivalence.
\end{proof}

\begin{notation}[Univalent Segal presheaves, Segal reflection, and globe collapses]
\label{not:exit-univalent-segal}
Let $n\geq0$, and let $\iota$ and $\mol_\Theta$ be as in \lk{theorem.20.1.18}{Theorem\nobreakspace 20.1.18\null }.
\begin{enumerate}[label=\textup{(\arabic*)}]
  \item\ilb{item:exit-univalent-segal-reflection}
    Write
    \[
      \Lseg=\Ran_\iota\mol_\Theta^*\,\Lseg_{\Theta_n}(\mol_\Theta^*)^{-1}\iota^*\colon
      \PSh\bigl(\PastR[+]{n}\bigr)\longrightarrow\Seg\bigl(\PastR[+]{n}\bigr)
    \]
    for the left adjoint to the inclusion $\Seg(\PastR[+]{n})\hookrightarrow\PSh(\PastR[+]{n})$ (\lk{theorem.20.1.18}{Theorem\nobreakspace 20.1.18\null }, \lk{notation.5.3.6}{Notation\nobreakspace 5.3.6\null }).
  \item\ilb{item:exit-univalent-segal-catn}
    Write $\Catn{n}\hookrightarrow\Seg(\PastR[+]{n})$ for the composite of the reflective full inclusion $N_{\Theta_n}\colon\Catn{n}\hookrightarrow\Seg(\Theta_n)$ (\lk{proposition.A.3.17}{Proposition\nobreakspace A.3.17\null }) with the equivalence $\Ran_\iota\mol_\Theta^*\colon\Seg(\Theta_n)\xrightarrow{\simeq}\Seg(\PastR[+]{n})$ (\lk{theorem.20.1.18}{Theorem\nobreakspace 20.1.18\null }).
  \item\ilb{item:exit-univalent-segal-globe-collapse}
    For every $1\leq k\leq n$, let $\gamma_k\colon\GlobeR{k}{n}\actto\GlobeR{k-1}{n}$ be the unique active morphism of $\PastR[+]{n}$ (up to contractible choice, via \lk{theorem.19.7.2}{Theorem\nobreakspace 19.7.2\null } and \lk{proposition.16.1.12}{Proposition\nobreakspace 16.1.12\null }) satisfying $\mol(\gamma_k)\simeq(\walkingid^{n-k})^*\walkingid$.
\end{enumerate}
\end{notation}

\begin{definition}[Invertible cells of a Segal presheaf]
\label{def:exit-invertible-cells}
Let $n\geq1$, let $1\leq k\leq n$, let $F\in\Seg(\PastR[+]{n})$, and let $H=(\mol_\Theta^*)^{-1}\iota^*F\in\Seg(\Theta_n)$ be its restriction to grid diagrams (\lk{theorem.20.1.18}{Theorem\nobreakspace 20.1.18\null }).
The \emph{$k$th row} of $F$ is the Segal space
\[
  F^{(k)}_m=(\delta_n^*H)_{1^{k-1},m,0^{n-k}}\qquad(m\geq0)
\]
(\lk{construction.5.3.2}{Construction\nobreakspace 5.3.2\null }, \lk{proposition.5.3.7}{Proposition\nobreakspace 5.3.7\null }), with space of objects $F^{(k)}_0\simeq F(\GlobeR{k-1}{n})$ and space of arrows $F^{(k)}_1\simeq F(\GlobeR{k}{n})$ (\lk{proposition.16.1.12}{Proposition\nobreakspace 16.1.12\null }).
An \emph{invertible $k$-cell} of $F$ is a point of $F(\GlobeR{k}{n})$ that is invertible in the homotopy category of $F^{(k)}$.
\end{definition}

\begin{corollary}[Globe collapses detect univalence]
\label{cor:exit-univalent-segal-presheaves}
Let $n\geq0$ and let $F\in\Seg(\PastR[+]{n})$.
Then $F$ lies in the reflective full subcategory $\Catn{n}\hookrightarrow\Seg(\PastR[+]{n})$ (\lk{notation.20.1.19}{Notation\nobreakspace 20.1.19\null }) if and only if, for every $1\leq k\leq n$, restriction along the active globe collapse $\gamma_k\colon\GlobeR{k}{n}\actto\GlobeR{k-1}{n}$,
\[
  \gamma_k^*\colon F\bigl(\GlobeR{k-1}{n}\bigr)\longrightarrow F\bigl(\GlobeR{k}{n}\bigr),
\]
is an equivalence onto the union of path components of invertible $k$-cells of $F$ (\lk{definition.20.1.20}{Definition\nobreakspace 20.1.20\null }).
\end{corollary}
\begin{proof}[prf:exit-univalent-segal-presheaves]
For $n=0$, both conditions hold for every $F$.
Let $n\geq1$, and let $H=(\mol_\Theta^*)^{-1}\iota^*F\in\Seg(\Theta_n)$ as in \lk{definition.20.1.20}{Definition\nobreakspace 20.1.20\null }.
By \lk{proposition.5.3.7}{Proposition\nobreakspace 5.3.7\null }, $\delta_n^*$ is an equivalence from $\Seg(\Theta_n)$ onto the reduced $n$-fold Segal spaces, and $\delta_n^*N_{\Theta_n}\simeq N_n$ by \lk{proposition.A.3.17}{Proposition\nobreakspace A.3.17\null }.
Hence $F$ lies in $\Catn{n}$ if and only if $\delta_n^*H$ is complete (\lk{theorem.A.3.6}{Theorem\nobreakspace A.3.6\null }).
By \lk{definition.1.1.13}{Definition\nobreakspace 1.1.13\null }, this means that for every $1\leq k\leq n$ and all $m_1,\ldots,m_{k-1}\geq0$, the row $[m]\mapsto(\delta_n^*H)_{m_1,\ldots,m_{k-1},m,0,\ldots,0}$ is a complete Segal space.
\begin{enumerate}[label=\textup{(\arabic*)}]
  \item If some $m_j=0$, then this row is constant by reducedness, hence complete.
  \item If all $m_j\geq1$, then the Segal condition in each direction $j<k$ expresses this row as an iterated fibre product of copies of $F^{(k)}$ over constant rows.
  Complete Segal spaces are closed under limits (\lk{theorem.A.3.6}{Theorem\nobreakspace A.3.6\null }), so the row is complete if $F^{(k)}$ is complete.
\end{enumerate}
Since $F^{(k)}$ is the row with $m_1=\cdots=m_{k-1}=1$, $F$ lies in $\Catn{n}$ if and only if $F^{(k)}$ is complete for every $1\leq k\leq n$.

The grid functor $\delta_n$ maps the projection $[1]\to[0]$ in coordinate~$k$, with the other coordinates fixed at $1^{k-1}$ and $0^{n-k}$, to the collapse $c_k\to c_{k-1}$ (\lk{construction.5.3.2}{Construction\nobreakspace 5.3.2\null }).
Under $\mol_\Theta$, this collapse corresponds to $\gamma_k$ (\lk{section*.2431}{Notation\nobreakspace 20.1.19\null \nobreakspace\textup{{\textup  {(3)}}\null }}).
Hence the degeneracy $F^{(k)}_0\to F^{(k)}_1$ is $\gamma_k^*$, and $F^{(k)}$ is complete if and only if $\gamma_k^*$ is an equivalence onto the union of path components of invertible $k$-cells of $F$.
\end{proof}

\begin{remark}[The Geometric Nerve Theorem in the literature]
\label{rem:exit-geometric-nerve-literature}
The Flagged--Segal Equivalence (\lk{theorem.5.3.28}{Theorem\nobreakspace 5.3.28\null }) identifies Segal $\Theta_n$-spaces with the \emph{flagged $(\infty,n)$-categories} of Ayala--Francis \cite[{Theorem~0.26}]{AF18}.
With \lk{theorem.20.1.18}{Theorem\nobreakspace 20.1.18\null }, we obtain the equivalences
\[
  \Seg\bigl(\PastR[+]{n}\bigr)\;\simeq\;\Seg(\Theta_n)\;\simeq\;\fCatn{n}.
\]
Thus a flagged $(\infty,n)$-category is a presheaf on escaping pasting diagrams that satisfies excision for strong transverse cuts, and its values on grid diagrams determine it.
By \lk{theorem.5.4.1}{Theorem\nobreakspace 5.4.1\null }, it is also an algebra of $\Tmon{n}$ in $\Cpd_n$.
The $(\infty,n)$-categories are the flagged ones that satisfy the univalence condition of \lk{corollary.20.1.21}{Corollary\nobreakspace 20.1.21\null }.
Their reflector $\Luniv$ has an algebraic description: the Localization Formula (\lk{theorem.10.7.3}{Theorem\nobreakspace 10.7.3\null }) of Part~I computes its values on molecules with discrete generator spaces as colimits over localization presentations.
In Part~IV, \lk{theorem.25.7.2}{Theorem\nobreakspace 25.7.2\null } makes the geometric nerve monoidal for the lax Gray tensor product of stabilized pasting diagrams.

Ayala, Francis, and Rozenblyum label vari-framed disks by $(\infty,n)$-categories.
To $C\in\Catn{n}$ they assign the functor $M\mapsto\Map_{\Catn{n}}(\mathfrak C(M),C)$, covariant in the compact vari-framed disk-stratified $n$-manifold~$M$ \cite[{arXiv:1504.04007v7, Notation~4.9}]{AFR18a}.
For $n<3$, they state that this assignment is fully faithful in $C$ \cite[{Corollary~4.12}]{AFR18a}, and that so is its extension to compact vari-framed $n$-manifolds by factorization homology \cite[{Theorem~0.2}]{AFR18a}.
Their argument invokes the stated full faithfulness of the cellular realization of $\Theta_n^{\op}$ in vari-framed disks for $n<3$ \cite[{Theorem~3.59}]{AFR18a}.
\lk{theorem.20.1.18}{Theorem\nobreakspace 20.1.18\null } is a flagged-stratified PL counterpart of these results in every dimension $n\geq0$.
The flag condition excludes folds of strata over their trailing coordinates (\lk{remark.13.7.6}{Remark\nobreakspace 13.7.6\null }), so escaping pasting diagrams have no cups and caps, and the theorem requires no duals.
\end{remark}

\section{Atomic windows}\label{sec:exit-windows}

Atomic windows into an escaping pasting diagram $Y$ (\lk{definition.20.2.3}{Definition\nobreakspace 20.2.3\null }) classify the generator occurrences of $\mol Y$ (\lk{theorem.20.2.5}{Theorem\nobreakspace 20.2.5\null }).

\begin{definition}[Cylindrical cones]
\label{def:exit-cylindrical-cones}
Let $n\geq0$ and $0\leq k\leq n$.
For $k\geq1$ and $B\in\partial\PastR{k}_0$, let $C\in\Past(\FlagR{k})$ be a geometric $k$-atom (\lk{definition.14.7.2}{Definition\nobreakspace 14.7.2\null }) that represents $\Cone(B)$ under the equivalence $(\PastR{k}_0)_{\mathrm{atom}}\simeq\Gen_k(\ArrayR{k}_0)$ (\lk{definition.15.3.17}{Definition\nobreakspace 15.3.17\null }, \lk{section*.1795}{Proposition\nobreakspace 14.7.21\null \nobreakspace\textup{{\textup  {(ii)}}\null }}).
For $k=0$, let $B$ be the unique point of $\partial\PastR{0}_0=\ast$, and let $C=\R^0$.
A \emph{cylindrical $k$-cone} on $B$ is the compact pasting diagram $C\times\R^{n-k}\in\Past(\FlagR{n})$ for such a $C$ (\lk{lemma.13.6.14}{Lemma\nobreakspace 13.6.14\null }), also written $\Cone(B)\times\R^{n-k}$.
Its \emph{apex stratum} is $\{o\}\times\R^{n-k}$, where $\{o\}$ is the unique $0$-dimensional stratum of $C$.
\end{definition}

\begin{definition}[Geometric atoms]
\label{def:exit-geometric-atoms}
Let $n\geq0$.
Let $\AtomR{n}\hookrightarrow(\PastR[+]{n})^{\Inert}$ be the replete full subcategory spanned by all objects in the path components of cylindrical $k$-cones ($0\leq k\leq n$; \lk{definition.20.2.1}{Definition\nobreakspace 20.2.1\null }).
For $0\leq k\leq n$, an object of $\AtomR{n}$ lying in the path component of a cylindrical $k$-cone is called \emph{$k$-atomic}.
\end{definition}

\begin{definition}[Atomic windows]
\label{def:exit-windows}
Let $n\geq0$, and let $Y\in\PastR[+]{n}$ be an escaping pasting diagram.
Its $\infty$-category of \emph{atomic windows} is the pullback
\[
  \Win(Y)
  =\AtomR{n}\mathop{\times}_{(\PastR[+]{n})^{\Inert}}\bigl((\PastR[+]{n})^{\Inert}\bigr)_{/Y}
\]
(\lk{definition.20.2.2}{Definition\nobreakspace 20.2.2\null }).
For $0\leq k\leq n$, a window $A\inertto Y$ in $\Win(Y)$ is \emph{$k$-atomic} if its source $A\in\AtomR{n}$ is $k$-atomic, and $\Win_k(Y)\hookrightarrow\Win(Y)$ denotes the full subcategory spanned by $k$-atomic windows.
\end{definition}

\begin{lemma}[The maximal subgroupoid of an atomic slice]
\label{lem:exit-atomic-slice-generators}
Let $n\geq0$.
For every $X\in\Cpd_n$, there is an equivalence of spaces, natural in $X$,
\[
  \bigl((\Atom_n)_{/X}\bigr)^{\simeq}\;\simeq\;\coprod_{k=0}^n\Gen_k(X),
\]
under which the summand $\Gen_k(X)$ consists of the objects whose source is the computad of a $k$-atom.
\end{lemma}
\begin{proof}[prf:exit-atomic-slice-generators]
For $0\leq k\leq n$, put $\mathscr B_k=(\partial\Mol_k)^{\simeq}$, and let $j_k\colon\mathscr B_k\hookrightarrow\Atom_n$, $b\mapsto\Gen(\At b)$, be the fully faithful functor of \lk{corollary.3.3.15}{Corollary\nobreakspace 3.3.15\null }.
By \lk{definition.3.3.2}{Definition\nobreakspace 3.3.2\null }, every object of $\Atom_n$ lies in the image of some $j_k$.
The computad $\Gen(\At b)$ has one $k$-generator and no generators of dimension greater than~$k$ (\lk{definition.3.3.1}{Definition\nobreakspace 3.3.1\null }), so the images of $j_k$ and $j_l$ are disjoint for $k\neq l$.
Hence the functors $j_k$ induce an equivalence $\coprod_{k=0}^n\mathscr B_k\xrightarrow{\simeq}\Atom_n^{\simeq}$.

The source projection $(\Atom_n)_{/X}\to\Atom_n$ is the right fibration classified by the presheaf $N_{\Atom_n}(X)=\Map_{\Cpd_n}(-,X)$ (\lk{theorem.3.3.12}{Theorem\nobreakspace 3.3.12\null }, \lk{proposition.A.1.2}{Proposition\nobreakspace A.1.2\null }).
Since a right fibration is conservative, the maximal subgroupoid of $(\Atom_n)_{/X}$ is its pullback to $\Atom_n^{\simeq}$, and we obtain
\[
  \bigl((\Atom_n)_{/X}\bigr)^{\simeq}
  \;\simeq\;
  \coprod_{k=0}^n\mathscr B_k\mathop{\times}_{\Atom_n}(\Atom_n)_{/X}.
\]
The $k$th summand is the space over $\mathscr B_k$ classified by $j_k^*N_{\Atom_n}(X)$.
By \lk{corollary.3.3.15}{Corollary\nobreakspace 3.3.15\null }, this space is $\Gen_k^{\partial}(X)$, whose total space is $\Gen_k(X)$ (\lk{section*.286}{Construction\nobreakspace 3.3.8\null \nobreakspace\textup{{\textup  {(2)}}\null }}).
All these equivalences are natural in $X$.
\end{proof}

\begin{theorem}[Generators are atomic windows]
\label{thm:exit-windows}
Let $n\geq0$.
\begin{enumerate}[label=\textup{(\roman*)}]
  \item\ilb{item:exit-windows-geometric-atoms-escape-moduli-equivalence} For every $0\leq k\leq n$ and every $B\in\partial\PastR{k}_0$, naturally in $B$,
  \[
    \mol\bigl(\Cone(B)\times\R^{n-k}\bigr)\;\simeq\;(\walkingid^{n-k})^*\At\bigl((\partial\mol)(B)\bigr),
  \]
  where $\partial\mol$ is the boundary molecule equivalence (\lk{notation.16.1.3}{Notation\nobreakspace 16.1.3\null }) and, for $k=0$, takes the value $\varnothing\in\partial\Mol_0$.
  The Escape Moduli equivalence $\mol\colon\PastR[+]{n}\xrightarrow{\simeq}\Mol_n^+$ (\lk{theorem.19.7.2}{Theorem\nobreakspace 19.7.2\null }) restricts to an equivalence of $\infty$-categories
  \[
    \mol\colon\AtomR{n}\xrightarrow{\;\simeq\;}\Atom_n.
  \]
  \item\ilb{item:exit-windows-classify-generator-occurrences} For every $Y\in\PastR[+]{n}$ and every $0\leq k\leq n$, $\mol$ induces equivalences, naturally in $Y\in(\PastR[+]{n})^{\Inert}$,
  \[
    \Win(Y)\xrightarrow{\;\simeq\;}(\Atom_n)_{/\Gen(\mol Y)},
    \qquad
    \Win_k(Y)^{\simeq}\xrightarrow{\;\simeq\;}\Gen_k(\mol Y).
  \]
\end{enumerate}
\end{theorem}
\begin{proof}[prf:exit-windows]
\emph{Assertion~\lk{section*.2434}{\textup{{\textup  {(i)}}\null }}.}
For $k=0$, $\Cone(\ast)\times\R^n=\GlobeR{0}{n}$ maps under $\mol$ to $(\walkingid^n)^*c_0=(\walkingid^n)^*\At(\varnothing)$ by \lk{proposition.16.1.12}{Proposition\nobreakspace 16.1.12\null }.
For $1\leq k\leq n$, \lk{proposition.16.1.5}{Proposition\nobreakspace 16.1.5\null } gives $\mol(\Cone(B))\simeq\At((\partial\mol)(B))$ naturally in $B\in\partial\PastR{k}_0$, and applying \lk{section*.2039}{Proposition\nobreakspace 16.1.11\null \nobreakspace\textup{{\textup  {(ii)}}\null }} $n-k$ times yields $\mol(\Cone(B)\times\R^{n-k})\simeq(\walkingid^{n-k})^*\At((\partial\mol)(B))$.
We combine three facts:
\begin{enumerate}[label=\textup{(\arabic*)}]
  \item for $k\geq1$, the geometric cone $\Cone\colon\partial\PastR{k}_0\xrightarrow{\simeq}\Gen_k(\ArrayR{k}_0)$ is an equivalence (\lk{section*.2026}{Theorem\nobreakspace 15.3.18\null \nobreakspace\textup{{\textup  {(ii)}}\null }});
  \item $\At\colon\partial\Mol_k\hookrightarrow\Mol_k$ is fully faithful (\lk{theorem.3.3.3}{Theorem\nobreakspace 3.3.3\null });
  \item $(\walkingid^{n-k})^*\colon\Mol_k\hookrightarrow\Mol_n$ is fully faithful (\lk{section*.278}{Theorem\nobreakspace 3.2.3\null \nobreakspace\textup{{\textup  {(iv)}}\null }}).
\end{enumerate}
Hence $\mol$ restricts to a bijection from the set of path components of cylindrical $k$-cones in $\PastR{n}_0$ to the set of path components of $(\walkingid^{n-k})^*\At(A)$ ($A\in\partial\Mol_k$) in $\Mol_n^{\simeq}$.
Since a morphism $f$ of $\PastR[+]{n}$ is inert if and only if $\mol f$ is inert (\lk{theorem.19.7.2}{Theorem\nobreakspace 19.7.2\null }), $\mol$ restricts to an equivalence from $\AtomR{n}\hookrightarrow(\PastR[+]{n})^{\Inert}$ onto the full subcategory of $(\Mol_n^+)^{\Inert}$ spanned by the identity-extended atoms, which is equivalent to $\Atom_n$ by \lk{section*.737}{Proposition\nobreakspace 7.2.38\null \nobreakspace\textup{{\textup  {(ii)}}\null }}.

\emph{Assertion~\lk{section*.2435}{\textup{{\textup  {(ii)}}\null }}.}
By $(\PastR[+]{n})^{\Inert}\xrightarrow{\simeq}(\Mol_n^+)^{\Inert}$ (\lk{theorem.19.7.2}{Theorem\nobreakspace 19.7.2\null }), \lk{section*.2434}{\textup{{\textup  {(i)}}\null }}, \lk{definition.7.2.39}{Definition\nobreakspace 7.2.39\null }, and \lk{corollary.7.2.40}{Corollary\nobreakspace 7.2.40\null }, $\mol$ induces equivalences, naturally in $Y\in(\PastR[+]{n})^{\Inert}$,
\[
  \Win(Y)
  \xrightarrow{\;\simeq\;}
  \Atom_n\mathop{\times}_{(\Mol_n^+)^{\Inert}}\bigl((\Mol_n^+)^{\Inert}\bigr)_{/\mol Y}
  \xrightarrow{\;\simeq\;}
  (\Atom_n)_{/\Gen(\mol Y)}.
\]
Taking maximal subgroupoids and applying \lk{lemma.20.2.4}{Lemma\nobreakspace 20.2.4\null } to $X=\Gen(\mol Y)$ (\lk{notation.2.6.4}{Notation\nobreakspace 2.6.4\null }), we obtain the equivalences
\[
  \coprod_{k=0}^n\Win_k(Y)^{\simeq}
  \;\simeq\;
  \Win(Y)^{\simeq}
  \xrightarrow{\;\simeq\;}
  \bigl((\Atom_n)_{/\Gen(\mol Y)}\bigr)^{\simeq}
  \;\simeq\;
  \coprod_{k=0}^n\Gen_k(\mol Y).
\]
By~\lk{section*.2434}{\textup{{\textup  {(i)}}\null }}, $\mol$ sends a $k$-atomic window to an arrow whose source is the identity extension of a $k$-atom.
Hence the equivalence maps $\Win_k(Y)^{\simeq}$ onto $\Gen_k(\mol Y)$, naturally in $Y\in(\PastR[+]{n})^{\Inert}$.
\end{proof}

\section{Exit paths of conically-PL spaces}\label{sec:exit-exit-paths}

A conically-PL space of dimension at most~$n$ is conically stratified over $[n]$ by dimension (\lk{lemma.20.3.4}{Lemma\nobreakspace 20.3.4\null }).
Homotopies over $[n]$ induce natural equivalences between functors of exit-path $\infty$-categories (\lk{lemma.20.3.5}{Lemma\nobreakspace 20.3.5\null }).
The apex of an open cone is initial in its exit-path $\infty$-category (\lk{corollary.20.3.8}{Corollary\nobreakspace 20.3.8\null }).
For the conically smooth comparison of basic charts with opposite exit paths, see \lk{remark.20.6.14}{Remark\nobreakspace 20.6.14\null }.

\begin{definition}[Exit simplices]
\label{def:exit-exit-simplices}
Let $A$ be a poset with the Alexandroff topology of upward-closed subsets.
In this chapter, an \emph{$A$-stratified space} is a topological space $X$ with a continuous map $d_X\colon X\to A$, and $X_a=d_X^{-1}(a)$ is its \emph{$a$-stratum} for $a\in A$.
The simplicial subset $\Sing^A(X)\subseteq\Sing(X)$ of \emph{exit simplices} has as $m$-simplices the continuous maps $f\colon\abs{\Delta^m}\to X$ for which there exists a chain $a_0\leq\cdots\leq a_m$ in $A$ such that, for every $t\in\abs{\Delta^m}$,
\[
  d_X\bigl(f(t)\bigr)=a_{\max\{r:t_r>0\}}.
\]
\end{definition}

\begin{notation}[Dimension and closure stratifications, exit categories, and constructible sheaves]
\label{not:exit-dimension-stratification}
Write $[n]=\{0<1<\cdots<n\}$ for the poset of stratum dimensions.
Let $X\in\PLStrat$ (\lk{definition.11.2.26}{Definition\nobreakspace 11.2.26\null }) have dimension at most~$n$.
For $x\in X$, let $S_x$ be the stratum containing $x$.
Let $P_X$ be the set of strata ordered by $S\leq S'$ if and only if $S\subseteq\overline{S'}$.
Write
\[
  \begin{aligned}
    d_X\colon X&\longrightarrow[n], & x&\longmapsto\dim S_x,\\
    s_X\colon X&\longrightarrow P_X, & x&\longmapsto S_x.
  \end{aligned}
\]
Write $\Exit(X)=\Sing^{[n]}(X)$ for $(X,d_X)$ (\lk{definition.20.3.1}{Definition\nobreakspace 20.3.1\null }).
For an open subset $U\subseteq X$ (in particular $U\subseteq\R^n$ with $E\in\PLStrat$ on a space containing $U$), write $(U,E)$ for $(U,E|_U)$ and $\Exit(U,E)=\Exit(U,E|_U)$.
For a subspace $K\subseteq X$ of a conically $[n]$-stratified space $(X,d_X)$ such that $(K,d_X|_K)$ is conically $[n]$-stratified, write $\Exit(K,d_X)=\Sing^{[n]}(K,d_X|_K)$.
For $Y\in\Past^+(\FlagR{n})$, write $\Shv^{\mathrm{cbl}}(\R^n,Y)=\Shv_{[n]}^{\mathrm{cbl}}(\R^n)$ for the $\infty$-category of $[n]$-constructible sheaves of spaces on $(\R^n,d_Y)$ (\lk{theorem.A.12.3}{Theorem\nobreakspace A.12.3\null }).
\end{notation}

\begin{definition}[Open cones on stratified spaces]
\label{def:exit-open-cone}
Let $A$ be a poset, let $a\in A$, and let $L$ be a topological space stratified over $A_{>a}$ (in particular $A=[n]$, $a=d<n$, and $A_{>d}=[n]_{>d}$).
The \emph{open cone} on $L$ is the space
\[
  C(L)=\{o\}\amalg\bigl((0,1)\times L\bigr),
\]
topologized so that $(0,1)\times L$ is open with the product topology and the sets $U_\varepsilon=\{o\}\cup((0,\varepsilon)\times L)$ ($\varepsilon\in(0,1)$) form a neighbourhood basis of the \emph{apex}~$o$.
Write $[s,y]$ for $(s,y)\in(0,1)\times L$, and set $[0,y]=o$ for every $y\in L$.
Endow $C(L)$ with the $A$-stratification given by $d_{C(L)}(o)=a$ and $d_{C(L)}([s,y])=d_L(y)$ for $0<s<1$ and $y\in L$.
\end{definition}

\begin{lemma}[Conically-PL spaces are conically stratified by dimension]
\label{lem:exit-dimension-conical}
Let $n\geq0$ and let $X\in\PLStrat$ have dimension at most~$n$ (\lk{notation.20.3.2}{Notation\nobreakspace 20.3.2\null }).
Then $d_X\colon X\to[n]$ and $s_X\colon X\to P_X$ are continuous for the Alexandroff topologies, $(X,d_X)$ is conically $[n]$-stratified, $\Sing^{P_X}(X)=\Sing^{[n]}(X)$ as simplicial subsets of $\Sing(X)$, and the maximal subgroupoid of $\Exit(X)=\Sing^{[n]}(X)$ is
\[
  \Exit(X)^{\simeq}=\coprod_{d=0}^n\Sing(X_d).
\]
\end{lemma}
\begin{proof}[prf:exit-dimension-conical]
\emph{Step~1: $d_X$ and $s_X$ are continuous and admit conical charts at every $x\in X$.}
By \lk{section*.1297}{Proposition\nobreakspace 11.2.31\null \nobreakspace\textup{{\textup  {(ii)}}\null }}, the closure of every stratum of $X$ is a locally finite union of strata of lower or equal dimension.
Hence the preimage under $s_X$ (respectively $d_X$) of every downward-closed subset of $P_X$ (respectively $[n]$) is closed in $X$, so $s_X$ and $d_X$ are continuous for the Alexandroff topologies.

Let $x\in X$ lie in the $d$-dimensional stratum $S_x$.
Let $\varphi\colon U_0\xrightarrow{\cong}V'\times\Cone_{<\varepsilon}(L)$ be a shrunk basic chart of $X$ at $x$ with compact link $L$ (\lk{lemma.11.2.30}{Lemma\nobreakspace 11.2.30\null }), where $V'$ is a connected open box in the one-stratum factor $M=\R^d$ or $M=\R^{d-1}\times[0,\infty)$.
Then $S_x\cap U_0=\varphi^{-1}(V'\times\{0\})$, and for each stratum $L_q$ of $L$ the set $\varphi^{-1}(V'\times(0,\varepsilon)L_q)$ is a connected component of $S_q\cap U_0$ for a single stratum $S_q\neq S_x$ of $X$ (\lk{section*.1294}{Lemma\nobreakspace 11.2.30\null \nobreakspace\textup{{\textup  {(iii)}}\null }}).
This component is open in $S_q$, and the model stratum $V'\times(0,\varepsilon)L_q$ has dimension $d+1+\dim L_q$, so $\dim S_q=d+1+\dim L_q>d$ (\lk{section*.1296}{Proposition\nobreakspace 11.2.31\null \nobreakspace\textup{{\textup  {(i)}}\null }}).
As $t\to0$, the points $\varphi^{-1}(v,t\ell)$ with $\ell\in L_q$ converge to $\varphi^{-1}(v,0)\in S_x$, so $S_x\cap\overline{S_q}\neq\varnothing$ and $S_x<S_q$ in $P_X$ (\lk{section*.1297}{Proposition\nobreakspace 11.2.31\null \nobreakspace\textup{{\textup  {(ii)}}\null }}).
If $L_q\leq L_{q'}$ in the frontier poset $Q_L$ of $L$, then each $\varphi^{-1}(v,t\ell)$ with $\ell\in L_q$ is a limit of points $\varphi^{-1}(v,t\ell_j)$ with $\ell_j\in L_{q'}$.
Hence $S_q\cap\overline{S_{q'}}\neq\varnothing$, so $S_q\leq S_{q'}$ in $P_X$ and $\dim S_q\leq\dim S_{q'}$ (\lk{section*.1297}{Proposition\nobreakspace 11.2.31\null \nobreakspace\textup{{\textup  {(ii)}}\null }}).
Thus the labellings
\[
  \lambda\colon L\to[n]_{>d},\quad y\mapsto\dim S_q,
  \qquad
  \mu\colon L\to(P_X)_{>S_x},\quad y\mapsto S_q
  \qquad(y\in L_q)
\]
factor through monotone maps on $Q_L$.
Preimages of downward-closed subsets of $Q_L$ are closed subcomplexes of $L$ (\lk{corollary.11.2.32}{Corollary\nobreakspace 11.2.32\null }, \lk{definition.11.2.11}{Definition\nobreakspace 11.2.11\null }), so $L\to Q_L$, $\lambda$, and $\mu$ are continuous for the Alexandroff topologies.
Since $L$ is compact, the map $o\mapsto0$ and $[s,\ell]\mapsto\varepsilon s\,\ell$ is a homeomorphism from the open cone $C(L)$ (\lk{definition.20.3.3}{Definition\nobreakspace 20.3.3\null }) onto $\Cone_{<\varepsilon}(L)$ (and $[s,\ell]\mapsto(\ell,s/(1-s))$, $o\mapsto\ast$ identifies $C(L)$ with the open cone $\{\ast\}\cup(L\times\R_{>0})$).
Composed with this homeomorphism, $\varphi^{-1}$ is an open embedding $V'\times C(L)\hookrightarrow X$ of stratified spaces over $[n]$ for $\lambda$ and over $P_X$ for $\mu$, with image containing $x$.
This is a conical chart at $x$ in the sense of \cite[{Definition~A.5.5, p.~1422}]{Lur17}, whose first factor may be an arbitrary topological space, here the box $V'$.

\emph{Step~2: $\Sing^{P_X}(X)\subseteq\Sing^{[n]}(X)$.}
Since $S\leq S'$ in $P_X$ implies $\dim S\leq\dim S'$ (\lk{section*.1297}{Proposition\nobreakspace 11.2.31\null \nobreakspace\textup{{\textup  {(ii)}}\null }}), every $P_X$-exit simplex is an $[n]$-exit simplex, giving $\Sing^{P_X}(X)\subseteq\Sing^{[n]}(X)$.

\emph{Step~3: $\Sing^{[n]}(X)\subseteq\Sing^{P_X}(X)$.}
Let $f\colon\abs{\Delta^m}\to X$ lie in $\Sing^{[n]}(X)_m$ over $a_0\leq\cdots\leq a_m$.
For each $0\leq r\leq m$, the connected subset $\Sigma_r=\{t\in\abs{\Delta^m}:t_r>0,\ t_k=0\text{ for }k>r\}$ maps into $X_{a_r}$, hence into a single stratum $S_r$ of $X$ by mutual separation of equal-dimension strata (\lk{section*.1297}{Proposition\nobreakspace 11.2.31\null \nobreakspace\textup{{\textup  {(ii)}}\null }}).
Whenever $r<r'$, $\Sigma_r\subseteq\overline{\Sigma_{r'}}$ gives $S_r\cap\overline{S_{r'}}\neq\varnothing$ and hence $S_r\leq S_{r'}$ in $P_X$ (\lk{section*.1297}{Proposition\nobreakspace 11.2.31\null \nobreakspace\textup{{\textup  {(ii)}}\null }}).
Thus $f\in\Sing^{P_X}(X)_m$, proving $\Sing^{P_X}(X)=\Sing^{[n]}(X)$.

\emph{Step~4: the maximal subgroupoid of $\Exit(X)$.}
By \lk{theorem.A.12.1}{Theorem\nobreakspace A.12.1\null }, the equivalences of $\Exit(X)=\Sing^{[n]}(X)$ are the single-stratum edges, giving $\Exit(X)^{\simeq}=\coprod_{d=0}^n\Sing(X_d)$.
\end{proof}

\begin{lemma}[Homotopy invariance of exit paths]
\label{lem:exit-exit-homotopy-invariance}
Let $n\geq0$, let $X$ and $Y$ be conically $[n]$-stratified spaces, and let $f_0,f_1\colon X\to Y$ be continuous maps over $[n]$, that is, with $d_Y\circ f_0=d_Y\circ f_1=d_X$.
If there exists a homotopy $H\colon X\times[0,1]\to Y$ from $f_0$ to $f_1$ over $[n]$, that is, with $d_Y(H(x,s))=d_X(x)$ for all $(x,s)\in X\times[0,1]$, then $\Exit(f_0)\simeq\Exit(f_1)$ in $\Fun(\Exit(X),\Exit(Y))$.
Consequently, every homotopy equivalence $f\colon X\to Y$ over $[n]$ induces a categorical equivalence $\Exit(f)\colon\Exit(X)\xrightarrow{\simeq}\Exit(Y)$.
\end{lemma}
\begin{proof}[prf:exit-exit-homotopy-invariance]
Equip $X\times[0,1]$ with $d(x,s)=d_X(x)$.
Let $(\alpha,\sigma)$ be an $m$-simplex of $\Delta^1\times\Exit(X)$.
Then $d\circ(\sigma,\abs{\alpha})=d_X\circ\sigma$, so $(\sigma,\abs{\alpha})$ is an exit simplex of $X\times[0,1]$.
Hence these maps define a map of simplicial sets $\Delta^1\times\Exit(X)\to\Exit(X\times[0,1])$.
Composing with $\Exit(H)$ produces a natural transformation $\eta\colon\Exit(f_0)\Rightarrow\Exit(f_1)$ in $\Fun(\Exit(X),\Exit(Y))$ whose component at every $x\in\Exit(X)_0$ is the single-stratum edge $s\mapsto H(x,s)$, hence an equivalence by \lk{theorem.A.12.1}{Theorem\nobreakspace A.12.1\null }.
Thus $\eta$ is a natural equivalence (\lk{proposition.A.1.6}{Proposition\nobreakspace A.1.6\null }).
For the second statement, let $g\colon Y\to X$ be a homotopy inverse of $f$ over $[n]$.
By the first statement, the homotopies $g\circ f\simeq\id_X$ and $f\circ g\simeq\id_Y$ over $[n]$ show that $\Exit(g)$ is an inverse of $\Exit(f)$.
\end{proof}

\begin{corollary}[Clamping onto a box induces exit-path equivalences]
\label{cor:exit-clamp-retraction}
Let $n\geq0$, let $V\subseteq U\subseteq\R^n$ be convex open subsets with $E\in\PLStrat$ on $U$, and suppose there exists a closed coordinate box $B\subseteq V$ such that $d_E((1-s)x+s\clamp_B(x))=d_E(x)$ for every $(x,s)\in U\times[0,1]$ (\lk{notation.17.1.2}{Notation\nobreakspace 17.1.2\null }, \lk{notation.20.3.2}{Notation\nobreakspace 20.3.2\null }).
Then the inclusion $\iota\colon(V,E)\to(U,E)$ induces a categorical equivalence $\Exit(V,E)\xrightarrow{\simeq}\Exit(U,E)$.
\end{corollary}
\begin{proof}[prf:exit-clamp-retraction]
For $n=0$, the only box is $\R^0$, so $V=U$ and $\iota$ is the identity.
Let $n\geq1$, and put $H(x,s)=(1-s)x+s\clamp_B(x)$.
Since $V$ and $U$ are convex, $H$ restricts to homotopies over $[n]$ from $\id_U$ to $\iota\circ\clamp_B$ on $U$ and from $\id_V$ to $\clamp_B\circ\iota$ on $V$.
Since $(V,E)$ and $(U,E)$ are conically $[n]$-stratified (\lk{lemma.20.3.4}{Lemma\nobreakspace 20.3.4\null }), \lk{lemma.20.3.5}{Lemma\nobreakspace 20.3.5\null } yields $\Exit(V,E)\xrightarrow{\simeq}\Exit(U,E)$.
\end{proof}

\begin{construction}[The cone comparison map]
\label{con:exit-cone-comparison}
Let $0\leq d<n$, let $L$ be a conically $[n]_{>d}$-stratified space, and let $C(L)$ be its open cone (\lk{definition.20.3.3}{Definition\nobreakspace 20.3.3\null }).
Write $-\infty$ for the cone vertex of $K^{\triangleleft}$ for every simplicial set $K$, and set $\Delta^{-1}=\varnothing$.
An $m$-simplex of $\Sing^{[n]}(L)^{\triangleleft}$ is a join $\Delta^p\star\tau$ with $p,q\geq-1$ and $p+q+1=m$, whose first $p+1$ vertices are $-\infty$ and whose last $q+1$ vertices span a simplex $\tau\in\Sing^{[n]}(L)_q$, which is absent for $q=-1$.
The \emph{cone comparison map}
\[
  \operatorname{rad}_L\colon\Sing^{[n]}(L)^{\triangleleft}\longrightarrow\Sing^{[n]}\bigl(C(L)\bigr)
\]
is the strict simplicial map sending $\Delta^p\star\tau$ to the following map $\abs{\Delta^m}\to C(L)$:
\begin{enumerate}[label=\textup{(\arabic*)}]
  \item for $q=-1$, the constant map at $o$;
  \item for $p=-1$, the map $v\mapsto[\tfrac12,\tau(v)]$;
  \item for $p,q\geq0$, the map
  \[
    (1-s)u+sv\longmapsto\bigl[\tfrac12 s,\,\tau(v)\bigr]
    \qquad\bigl(u\in\abs{\Delta^p},\ v\in\abs{\Delta^q},\ s\in[0,1]\bigr),
  \]
  where $\abs{\Delta^m}=\abs{\Delta^p}\star\abs{\Delta^q}$ and $[0,y]=o$.
\end{enumerate}
\end{construction}
\begin{proof}[prf:exit-cone-comparison]
For $q=-1$ and for $p=-1$, the map $\operatorname{rad}_L(\Delta^p\star\tau)$ is an exit simplex because $d_{C(L)}([\tfrac12,y])=d_L(y)$ for $y\in L$.
Let $p,q\geq0$, and let $x=(1-s)u+sv\in\abs{\Delta^p}\star\abs{\Delta^q}$.
If $s=0$, then the maximal positive barycentric index of $x$ is at most $p$, and $d_{C(L)}(\operatorname{rad}_L(\Delta^p\star\tau)(x))=d$.
If $s>0$, then the maximal positive barycentric index of $x$ is $p+1$ plus that of $v$ in $\Delta^q$, and $d_{C(L)}(\operatorname{rad}_L(\Delta^p\star\tau)(x))=d_L(\tau(v))>d$.
Each $\operatorname{rad}_L(\Delta^p\star\tau)$ is continuous.
Indeed, on $\{s>0\}$ the coordinates $s$ and $v$ depend continuously on $x$.
At $s=0$ the map takes the value $o$, and the preimage of each basic neighbourhood $U_\varepsilon$ of $o$ is the open set $\{s<2\varepsilon\}$.
The simplicial identities hold coordinatewise.
The faces $\{s=0\}$ and $\{s=1\}$ of $\operatorname{rad}_L(\Delta^p\star\tau)$ are the constant simplex at $o$ and $\operatorname{rad}_L(\tau)$, and the other faces and degeneracies act on $u$ or on $v$ alone.
Hence each $\operatorname{rad}_L(\Delta^p\star\tau)$ is an exit simplex (\lk{definition.20.3.1}{Definition\nobreakspace 20.3.1\null }), and $\operatorname{rad}_L$ is a simplicial map into $\Sing^{[n]}(C(L))$.
\end{proof}

\begin{corollary}[The cone point is initial]
\label{cor:exit-cone-point-initial}
Let $0\leq d<n$ and let $L$ be a conically $[n]_{>d}$-stratified space.
Then the cone comparison map $\operatorname{rad}_L\colon\Sing^{[n]}(L)^{\triangleleft}\to\Sing^{[n]}(C(L))$ (\lk{construction.20.3.7}{Construction\nobreakspace 20.3.7\null }) is a categorical equivalence of $\infty$-categories.
The apex $o$ is an initial object of $\Sing^{[n]}(C(L))$.
\end{corollary}
\begin{proof}[prf:exit-cone-point-initial]
The target $\Sing^{[n]}(C(L))$ is an $\infty$-category (\lk{theorem.A.12.1}{Theorem\nobreakspace A.12.1\null }).
Every $[s_0,y]\in C(L)\setminus\{o\}$ is joined to $\operatorname{rad}_L(y)=[\tfrac12,y]$ by the single-stratum radial path $t\mapsto[(1-t)\tfrac12+ts_0,y]$, so $\operatorname{rad}_L$ is essentially surjective.

We verify full faithfulness on all pairs of objects:
\begin{enumerate}[label=\textup{(\arabic*)}]
  \item For $y_1,y_2\in L$, no exit path enters stratum $d$ from strata of dimension $>d$, so $\Sing^{[n]}((0,1)\times L)$ is full in $\Sing^{[n]}(C(L))$.
  Moreover, $y\mapsto(\tfrac12,y)$ is a homotopy equivalence $L\xrightarrow{\simeq}(0,1)\times L$ over $[n]$ via $((s,y),u)\mapsto((1-u)s+\tfrac12 u,y)$, so $\operatorname{rad}_L$ is fully faithful on $\Sing^{[n]}(L)$ by \lk{lemma.20.3.5}{Lemma\nobreakspace 20.3.5\null }.
  \item For $y\in L$, both $\Map_{\Sing^{[n]}(L)^{\triangleleft}}(y,-\infty)$ and $\Map_{\Sing^{[n]}(C(L))}(\operatorname{rad}_L(y),o)$ are empty since $d_L(y)>d$.
  \item On $(-\infty,-\infty)$, the mapping spaces are contractible since $\Sing(\{o\})=\Delta^0$ is full in $\Sing^{[n]}(C(L))$.
  \item For $(-\infty,y)$ with $z=\operatorname{rad}_L(y)=[\tfrac12,y]$, identify $\abs{\Delta^{m+1}}\cong([0,1]\times\abs{\Delta^m})/(\{0\}\times\abs{\Delta^m})$ via $(s,u)\mapsto(1-s,su)$.
  Consider the left mapping space $\Hom^L_{\Sing^{[n]}(C(L))}(o,z)$ of \cite[{Construction~4.6.5.1, \href{https://kerodon.net/tag/01KX}{Tag\nobreakspace 01KX}}]{Lur18} and \cite[{Remark~4.6.5.2, \href{https://kerodon.net/tag/01KY}{Tag\nobreakspace 01KY}}]{Lur18}, whose $m$-simplices are the $(m+1)$-simplices of $\Sing^{[n]}(C(L))$ with first vertex $o$ whose restriction to the face $\Delta^{\{1,\ldots,m+1\}}$ is constant at $z$.
  Because $[0,1]$ is compact Hausdorff, exponential adjointness identifies $\Hom^L_{\Sing^{[n]}(C(L))}(o,z)\cong\Sing(P)$, where $P$ is the space (with the compact-open topology) of continuous paths $\gamma\colon[0,1]\to C(L)$ with $\gamma(0)=o$, $\gamma(1)=z$, and $\gamma(s)=[\gamma^r(s),\gamma^L(s)]\in(0,1)\times L_{d_L(y)}$ for $s\in(0,1]$.
  Define $H\colon[0,1]\times P\to P$ by $H(t,\gamma)(0)=o$ and
  \[
    H(t,\gamma)(s)=\Bigl[(1-t)\gamma^r(s)+\tfrac12 st,\;\gamma^L\bigl(1-(1-t)(1-s)\bigr)\Bigr]
    \qquad\bigl(s\in(0,1]\bigr).
  \]
  For $s\in(0,1]$ and $t\in[0,1]$, both $(1-t)\gamma^r(s)+\tfrac12 st\in(0,1)$ and $1-(1-t)(1-s)=s+t(1-s)\in[s,1]\subseteq(0,1]$, so the adjoint $\widehat H\colon[0,1]\times P\times[0,1]\to C(L)$ is continuous on $[0,1]\times P\times(0,1]$.
  Let $(t_0,\gamma_0,0)\in[0,1]\times P\times[0,1]$ and $\varepsilon\in(0,1)$.
  Pick $\delta\in(0,\varepsilon)$ with $\gamma_0([0,\delta])\subseteq U_{\varepsilon/2}$.
  Then $W=\{\gamma\in P:\gamma([0,\delta])\subseteq U_{\varepsilon/2}\}$ is an open neighbourhood of $\gamma_0$ with $\widehat H([0,1]\times W\times[0,\delta])\subseteq U_\varepsilon$.
  Hence $H$ is continuous.
  Since $H(0,\gamma)=\gamma$ and $H(1,\gamma)(s)=[\tfrac12 s,y]$, $P$ is contractible, so $\Hom^L_{\Sing^{[n]}(C(L))}(o,z)\cong\Sing(P)$ is contractible.
\end{enumerate}
Hence $\operatorname{rad}_L$ is a categorical equivalence.
The cone vertex $-\infty$ is initial in $\Sing^{[n]}(L)^{\triangleleft}$ and $\operatorname{rad}_L(-\infty)=o$, so the apex $o$ is initial in $\Sing^{[n]}(C(L))$; passing to opposites gives $\operatorname{rad}_L^{\op}\colon(\Sing^{[n]}(L)^{\op})^{\triangleright}\xrightarrow{\simeq}\Sing^{[n]}(C(L))^{\op}$.
\end{proof}

\section{The exit-section fibration}\label{sec:exit-exit-sections}
We construct exit sections in the complete Segal model of inert escape families (\lk{theorem.A.3.6}{Theorem\nobreakspace A.3.6\null }, with $n=1$) and show that they form a cocartesian fibration over $(\PastR[+]{n})^{\Inert}$ (\lk{theorem.20.4.25}{Theorem\nobreakspace 20.4.25\null }).
Its straightening is the exit-path functor $\Exit_n$ (\lk{construction.20.5.1}{Construction\nobreakspace 20.5.1\null }), computed on diagrams and zooms in \lk{proposition.20.5.5}{Proposition\nobreakspace 20.5.5\null } and on chains of boxes in \lk{proposition.20.5.7}{Proposition\nobreakspace 20.5.7\null }.
The prototype is the absolute exit-path construction for conically smooth constructible bundles (\cite[{Definition~6.4.1}]{AFR18b}).

\begin{definition}[Inert escape families]
\label{def:exit-inert-escape-families}
Let $n\geq0$ and let $k,p\geq0$.
For all $0\leq r\leq s\leq k$, let $\iota_{r,s}\colon[1]\to[k]$ be the monotone map sending $0\mapsto r$ and $1\mapsto s$.
Define $\Esc^{\Inert}_{k,p}\subseteq\Past^+(\FlagR{n}\times\DSt{k}\times\Delta^p)$ (\lk{definition.13.6.4}{Definition\nobreakspace 13.6.4\null }, \lk{definition.13.9.5}{Definition\nobreakspace 13.9.5\null }) to be the subset of escape families $E$ such that for all $0\leq r\leq s\leq k$, the \emph{edge restriction} $(\abs{\iota_{r,s}}\times\id_{\Delta^p})^*E$, a base change in the sense of \lk{definition.13.3.2}{Definition\nobreakspace 13.3.2\null }, lies in the union of connected components $(\Past^+(\FlagR{n}\times\DSt{1}\times\Delta^\bullet))^{\Inert}_p$ spanned by inert morphisms (\lk{definition.18.4.5}{Definition\nobreakspace 18.4.5\null }).
Once $\Esc^{\Inert}_{\bullet,\bullet}$ is equipped with the bisimplicial operators of \lk{notation.20.4.3}{Notation\nobreakspace 20.4.3\null }, write $\mathcal B_\bullet=\abs{\Esc^{\Inert}_{\bullet,\bullet}}$ for its levelwise realization in the external $p$-direction.
\end{definition}

\begin{construction}[Exit sections of inert escape families]
\label{con:exit-exit-fibration}
Let $n\geq0$ and let $k,p\geq0$.
For $E\in\Esc^{\Inert}_{k,p}$ (\lk{definition.20.4.1}{Definition\nobreakspace 20.4.1\null }) and $(z,t,q)\in\R^n\times\abs{\Delta^k}\times\abs{\Delta^p}$, write $d_E(z,t,q)\in[n]$ for the dimension of the stratum of the component-refined fibre $i_{(t,q)}^*E$ containing $z$ (\lk{notation.20.3.2}{Notation\nobreakspace 20.3.2\null }).
Define $\ExSec_{k,p}$ to be the set of pairs $(E,x)$ consisting of $E\in\Esc^{\Inert}_{k,p}$ and a continuous map
\[
  x\colon\abs{\Delta^k}\times\abs{\Delta^p}\longrightarrow\R^n
\]
for which there exists a tuple $a=(a_0\leq a_1\leq\cdots\leq a_k)\in N([n])_k$ such that for every $0\leq r\leq k$ and every $(t,q)\in\Row_r^k\times\abs{\Delta^p}$ (\lk{definition.11.4.4}{Definition\nobreakspace 11.4.4\null }),
\[
  d_E\bigl(x(t,q),t,q\bigr)=a_r.
\]
Define $\pi_{k,p}\colon\ExSec_{k,p}\to\Esc^{\Inert}_{k,p}$ by $\pi_{k,p}(E,x)=E$.
Define $\dim_{\mathrm{rel}}\colon\ExSec_{k,p}\to N([n])_k$ by setting $\dim_{\mathrm{rel}}(E,x)_r=a_r$ for the tuple $a=(a_0\leq\cdots\leq a_k)$ above.
For every $0\leq j\leq n$, define $\ExSec^{(j)}_{k,p}\subseteq\ExSec_{k,p}$ to be the subset of pairs $(E,x)$ with constant tuple $\dim_{\mathrm{rel}}(E,x)=(n-j,\ldots,n-j)$, and write $\pi_{k,p}^{(j)}\colon\ExSec^{(j)}_{k,p}\to\Esc^{\Inert}_{k,p}$ for the restriction of $\pi_{k,p}$.
Once equipped with the bisimplicial operators of \lk{notation.20.4.3}{Notation\nobreakspace 20.4.3\null }, write $\ExSec_\bullet=\abs{\ExSec_{\bullet,\bullet}}$ and $\ExSec^{(j)}_\bullet=\abs{\ExSec^{(j)}_{\bullet,\bullet}}$ for their levelwise realizations in the external $p$-direction.
\end{construction}

\begin{notation}[Pullback operators on inert escape families and exit sections]
\label{not:exit-exit-section-operators}
Keep the data of \lk{definition.20.4.1}{Definition\nobreakspace 20.4.1\null } and \lk{construction.20.4.2}{Construction\nobreakspace 20.4.2\null }.
For all $k,\ell,p,p'\geq0$ and all monotone maps $\alpha\colon[\ell]\to[k]$ and $\sigma\colon[p']\to[p]$, define the pullback operators
\begin{equations*}[rL]
  (\alpha,\sigma)^*E &= (\abs{\alpha}\times\abs{\sigma})^*E,\\
  (\alpha,\sigma)^*(E,x) &= \bigl((\alpha,\sigma)^*E,\,x\circ(\abs{\alpha}\times\abs{\sigma})\bigr),
\end{equations*}
where $(\abs{\alpha}\times\abs{\sigma})^*E$ is the base change of \lk{definition.13.3.2}{Definition\nobreakspace 13.3.2\null }.
\end{notation}

\begin{lemma}[Exit sections form a levelwise Kan fibration]
\label{lem:exit-bisimplicial-kan}
Let $n\geq0$, and keep the notation of \lk{definition.20.4.1}{Definition\nobreakspace 20.4.1\null }--\lk{notation.20.4.3}{Notation\nobreakspace 20.4.3\null }.
\begin{enumerate}[label=\textup{(\roman*)}]
  \item\ilb{item:exit-bisimplicial-kan-structure}
    The pullback operators $(\alpha,\sigma)^*$ make $\Esc^{\Inert}_{\bullet,\bullet}$, $\ExSec_{\bullet,\bullet}$, and $\ExSec^{(j)}_{\bullet,\bullet}$ ($0\leq j\leq n$) strict bisimplicial sets, and make $\pi\colon\ExSec_{\bullet,\bullet}\to\Esc^{\Inert}_{\bullet,\bullet}$ and $\dim_{\mathrm{rel}}\colon\ExSec_{\bullet,\bullet}\to N([n])$ strict maps of bisimplicial sets, where $N([n])$ is constant in the external degree $p$.
  \item\ilb{item:exit-bisimplicial-kan-fibration}
    For every $k\geq0$ and every $0\leq j\leq n$, the projections
    \[
      \pi_k\colon\ExSec_{k,\bullet}\longrightarrow\Esc^{\Inert}_{k,\bullet},
      \qquad
      \pi_k^{(j)}\colon\ExSec^{(j)}_{k,\bullet}\longrightarrow\Esc^{\Inert}_{k,\bullet}
    \]
    are Kan fibrations of Kan complexes.
\end{enumerate}
\end{lemma}
\begin{proof}[prf:exit-bisimplicial-kan]
For $n=0$, for all $k,p\geq0$ the unique element of $\Esc^{\Inert}_{k,p}$ is $\DSt{k}\times\Delta^p$, the unique element of $\ExSec_{k,p}=\ExSec^{(0)}_{k,p}$ has the constant map to $\R^0$ with tuple $(0,\ldots,0)$, and $\pi_k=\pi_k^{(0)}$ is the identity on the constant singleton simplicial set $\Delta^0$.
Assume $n\geq1$.

\emph{Assertion~\lk{section*.2442}{\textup{{\textup  {(i)}}\null }}.}
Since each $\Row_r^k\times\abs{\Delta^p}$ is nonempty, the tuple $a$ in \lk{construction.20.4.2}{Construction\nobreakspace 20.4.2\null } is unique, so $\dim_{\mathrm{rel}}\colon\ExSec_{k,p}\to N([n])_k$ is well defined.
Let $k,\ell,p,p'\geq0$, let $\alpha\colon[\ell]\to[k]$ and $\sigma\colon[p']\to[p]$ be monotone maps, and let $E\in\Esc^{\Inert}_{k,p}$.
For all $0\leq r\leq s\leq\ell$, we have $\alpha\circ\iota_{r,s}=\iota_{\alpha(r),\alpha(s)}$ with $\alpha(r)\leq\alpha(s)$.
Setting $E_{r,s}=(\abs{\iota_{\alpha(r),\alpha(s)}}\times\id_{\Delta^p})^*E$, \lk{section*.1384}{Lemma\nobreakspace 13.3.3\null \nobreakspace\textup{{\textup  {(iv)}}\null }} and \lk{section*.2280}{Theorem\nobreakspace 18.4.2\null \nobreakspace\textup{{\textup  {(ii)}}\null }} give
\[
  (\abs{\iota_{r,s}}\times\id_{\Delta^{p'}})^*\bigl((\alpha,\sigma)^*E\bigr)
  =(\id_{\DSt{1}}\times\abs{\sigma})^*E_{r,s}.
\]
By \lk{section*.2279}{Theorem\nobreakspace 18.4.2\null \nobreakspace\textup{{\textup  {(i)}}\null }}, \lk{definition.18.4.5}{Definition\nobreakspace 18.4.5\null }, and \lk{lemma.19.5.3}{Lemma\nobreakspace 19.5.3\null }, the inert part $(\Past^+(\FlagR{n}\times\DSt{1}\times\Delta^\bullet))^{\Inert}$ is a union of connected components of a Kan complex.
Hence it is closed under the external simplicial operators $\sigma^*$, and the edge restriction above is inert.
Therefore $(\alpha,\sigma)^*E\in\Esc^{\Inert}_{\ell,p'}$.

Now let $(E,x)\in\ExSec_{k,p}$ with $\dim_{\mathrm{rel}}(E,x)=(a_0\leq\cdots\leq a_k)$, and put $E'=(\alpha,\sigma)^*E$ and $x'=x\circ(\abs{\alpha}\times\abs{\sigma})$.
For every $0\leq m\leq\ell$ and every $(t',q')\in\Row_m^\ell\times\abs{\Delta^{p'}}$, the identity $\max\circ\abs{\alpha}=\alpha\circ\max$ (\lk{lemma.11.4.9}{Lemma\nobreakspace 11.4.9\null }) gives $\abs{\alpha}(t')\in\Row_{\alpha(m)}^k$.
By \lk{section*.1381}{Lemma\nobreakspace 13.3.3\null \nobreakspace\textup{{\textup  {(i)}}\null }}, the component-refined fibre satisfies $i_{(t',q')}^*E'=i_{(\abs{\alpha}(t'),\abs{\sigma}(q'))}^*E$.
Hence
\[
  d_{E'}\bigl(x'(t',q'),t',q'\bigr)
  =d_E\bigl(x(\abs{\alpha}(t'),\abs{\sigma}(q')),\abs{\alpha}(t'),\abs{\sigma}(q')\bigr)
  =a_{\alpha(m)}.
\]
Since $\alpha$ is monotone, $(a_{\alpha(0)}\leq\cdots\leq a_{\alpha(\ell)})=\alpha^*(a)\in N([n])_\ell$.
Hence $(\alpha,\sigma)^*$ maps $\ExSec_{k,p}$ into $\ExSec_{\ell,p'}$ with $\dim_{\mathrm{rel}}\circ(\alpha,\sigma)^*=\alpha^*\circ\dim_{\mathrm{rel}}$.
In particular, $\alpha^*(n-j,\ldots,n-j)=(n-j,\ldots,n-j)$ for every $0\leq j\leq n$, so $(\alpha,\sigma)^*$ restricts to $\ExSec^{(j)}_{k,p}\to\ExSec^{(j)}_{\ell,p'}$.
By \lk{section*.1384}{Lemma\nobreakspace 13.3.3\null \nobreakspace\textup{{\textup  {(iv)}}\null }} and associativity of composition of continuous maps, $(\alpha\beta,\sigma\tau)^*=(\beta,\tau)^*\circ(\alpha,\sigma)^*$.
Hence $\Esc^{\Inert}_{\bullet,\bullet}$, $\ExSec_{\bullet,\bullet}$, and $\ExSec^{(j)}_{\bullet,\bullet}$ ($0\leq j\leq n$) are strict bisimplicial sets, and $\pi$ and $\dim_{\mathrm{rel}}$ are strict maps of bisimplicial sets.

\emph{Assertion~\lk{section*.2443}{\textup{{\textup  {(ii)}}\null }}.}
Fix $k\geq0$, $p\geq1$, and $0\leq i\leq p$, and consider a lifting problem
\[
  \dg{186}{104.09775pt}{29.96364pt}{28.21506pt}
\]
The horn $f$ assembles into a continuous map $\widetilde x\colon\abs{\Delta^k}\times\abs{\Lambda_i^p}\to\R^n$.
If $p=1$, then $\Lambda_i^p$ is a vertex; if $p\geq2$, then every facet of $\Lambda_i^p$ contains the vertex $v_i$.
Hence $\abs{\Lambda_i^p}$ is connected, so there is a single tuple $a=(a_0\leq\cdots\leq a_k)\in N([n])_k$ such that for every $0\leq r\leq k$ and every $(t,q)\in\Row_r^k\times\abs{\Lambda_i^p}$, $d_E(\widetilde x(t,q),t,q)=a_r$.
Applying \lk{theorem.18.2.6}{Theorem\nobreakspace 18.2.6\null } to $E\in\Past^+(\FlagR{n}\times\DSt{k}\times\Delta^p)$ at the vertex $q_0=v_i\in\abs{\Lambda_i^p}$ yields a stratified PL isomorphism
\[
  J\colon E_{q_0}\times\Delta^p\xrightarrow{\;\cong\;}E
  \qquad\text{over }\DSt{k}\times\Delta^p.
\]
Write $J(z,t,q)=(g(z,t,q),t,q)$ and $J^{-1}(w,t,q)=(h(w,t,q),t,q)$.
Because $J$ is a stratified PL isomorphism over $\DSt{k}\times\Delta^p$, for every $(t,q)\in\abs{\Delta^k}\times\abs{\Delta^p}$ the slice $g(-,t,q)\colon(\R^n,i_t^*E_{q_0})\xrightarrow{\cong}(\R^n,i_{(t,q)}^*E)$ is a stratified PL homeomorphism (\lk{section*.1381}{Lemma\nobreakspace 13.3.3\null \nobreakspace\textup{{\textup  {(i)}}\null }}, \lk{section*.1383}{Lemma\nobreakspace 13.3.3\null \nobreakspace\textup{{\textup  {(iii)}}\null }}) and therefore satisfies $d_E(g(z,t,q),t,q)=d_{E_{q_0}}(z,t)$ for every $z\in\R^n$.
Let $\rho\colon\abs{\Delta^p}\to\abs{\Lambda_i^p}$ be the PL horn retraction (\lk{lemma.13.11.4}{Lemma\nobreakspace 13.11.4\null }), and define $y\colon\abs{\Delta^k}\times\abs{\Delta^p}\to\R^n$ by
\[
  y(t,q)=g\Bigl(h\bigl(\widetilde x(t,\rho(q)),t,\rho(q)\bigr),t,q\Bigr).
\]
Then $y$ is continuous, restricts on $\abs{\Delta^k}\times\abs{\Lambda_i^p}$ to $\widetilde x$ since $\rho|_{\abs{\Lambda_i^p}}=\id$, and for every $0\leq r\leq k$ and every $(t,q)\in\Row_r^k\times\abs{\Delta^p}$ satisfies
\begin{equations*}[rL]
  d_E\bigl(y(t,q),t,q\bigr)
  &=d_{E_{q_0}}\bigl(h(\widetilde x(t,\rho(q)),t,\rho(q)),t\bigr)\\
  &=d_E\bigl(\widetilde x(t,\rho(q)),t,\rho(q)\bigr)
  =a_r.
\end{equations*}
Thus $(E,y)\in\ExSec_{k,p}$ solves the lifting problem with $\dim_{\mathrm{rel}}(E,y)=a$.
In particular, for every $0\leq j\leq n$, if $f(\Lambda_i^p)\subseteq\ExSec^{(j)}_{k,\bullet}$, then $a=(n-j,\ldots,n-j)$ and $(E,y)\in\ExSec^{(j)}_{k,p}$.
Since every edge restriction in \lk{definition.20.4.1}{Definition\nobreakspace 20.4.1\null } tests membership in a union of connected components of a Kan complex (\lk{section*.2279}{Theorem\nobreakspace 18.4.2\null \nobreakspace\textup{{\textup  {(i)}}\null }}), $\Esc^{\Inert}_{k,\bullet}$ is a union of connected components of the Kan complex $\Past^+(\FlagR{n}\times\DSt{k}\times\Delta^\bullet)$, so $\Esc^{\Inert}_{k,\bullet}$, $\ExSec_{k,\bullet}$, and $\ExSec^{(j)}_{k,\bullet}$ are Kan complexes.
\end{proof}

\begin{lemma}[Inert escape families realize the inert subcategory]
\label{lem:exit-inert-escape-realization}
Let $n\geq0$, and keep the notation of \lk{definition.20.4.1}{Definition\nobreakspace 20.4.1\null }.
For every $k\geq0$, $\Esc^{\Inert}_{k,\bullet}\subseteq\Past^+(\FlagR{n}\times\DSt{k}\times\Delta^\bullet)$ is a union of connected components, and its levelwise realization $\mathcal B_\bullet=\abs{\Esc^{\Inert}_{\bullet,\bullet}}$ is the wide subcategory $(\PastR[+]{n})^{\Inert}\subseteq\PastR[+]{n}$.
\end{lemma}
\begin{proof}[prf:exit-inert-escape-realization]
For $n=0$, both $\mathcal B_\bullet$ and $(\PastR[+]{0})^{\Inert}$ are the constant singleton $\Delta^0$.
Assume $n\geq1$.
Let $Y\in\Past^+(\FlagR{n}\times\Delta^p)$.
At every vertex $v$ of $\Delta^p$, the degenerate edge $s_0(Y)$ restricts to the identity morphism $s_0(Y_v)$ of $Y_v$ in $\PastR[+]{n}$, which is inert (\lk{theorem.19.7.2}{Theorem\nobreakspace 19.7.2\null }).
Hence $s_0(Y)$ lies in an inert component.
Thus $\Esc^{\Inert}_{0,\bullet}=\Past^+(\FlagR{n}\times\Delta^\bullet)$, and each $\Esc^{\Inert}_{k,\bullet}$ is the union of connected components of the Kan complex $\Past^+(\FlagR{n}\times\DSt{k}\times\Delta^\bullet)$ (\lk{section*.2279}{Theorem\nobreakspace 18.4.2\null \nobreakspace\textup{{\textup  {(i)}}\null }}) whose edge restrictions are inert.
By \lk{theorem.19.7.2}{Theorem\nobreakspace 19.7.2\null }, its levelwise realization $\mathcal B_\bullet=\abs{\Esc^{\Inert}_{\bullet,\bullet}}$ is the wide subcategory $(\PastR[+]{n})^{\Inert}$.
\end{proof}

\begin{definition}[Nested systems of conically stratified spaces]
\label{def:exit-nested-system}
Let $n\geq0$, and let $\mathcal Q$ be a small poset.
A \emph{nested system} $X_\bullet$ over $\mathcal Q$ consists of conically $[n]$-stratified spaces $(X_q,d_q)$, one for each $q\in\mathcal Q$, such that whenever $q\leq q'$ in $\mathcal Q$, $X_q$ is a subspace of $X_{q'}$ and $d_{q'}|_{X_q}=d_q$.
In particular, given a single conically $[n]$-stratified space $(X,d_X)$ and a family $K=(K_q)_{q\in\mathcal Q}$ of subspaces $K_q\subseteq X$ such that $K_q\subseteq K_{q'}$ whenever $q\leq q'$ and each $(K_q,d_X|_{K_q})$ is conically $[n]$-stratified, setting $X_q=(K_q,d_X|_{K_q})$ defines a nested system over $\mathcal Q$.
\end{definition}

\begin{definition}[Exit presentations]
\label{def:exit-exit-presentation}
Let $n\geq0$, let $\mathcal Q$ be a small poset, let $D\colon N(\mathcal Q)\to\Esc^{\Inert}_{\bullet,0}$ be a strict map of simplicial sets (\lk{definition.20.4.1}{Definition\nobreakspace 20.4.1\null }, \lk{section*.2442}{Lemma\nobreakspace 20.4.4\null \nobreakspace\textup{{\textup  {(i)}}\null }}) with induced functor $\bar D\colon N(\mathcal Q)\to\mathcal B=(\PastR[+]{n})^{\Inert}$ (\lk{lemma.20.4.5}{Lemma\nobreakspace 20.4.5\null }), and let $X_\bullet$ be a nested system over $\mathcal Q$ (\lk{definition.20.4.6}{Definition\nobreakspace 20.4.6\null }).
An \emph{exit presentation} of $D$ by $X_\bullet$ is a family of continuous maps $\Phi_\tau\colon\R^n\times\abs{\Delta^m}\to X_{q_m}$, one for each $m\geq0$ and each $\tau=(q_0\leq\cdots\leq q_m)\in N(\mathcal Q)_m$, satisfying the following four conditions:
\begin{enumerate}[label=\textup{(\arabic*)}]
  \item\ilb{item:exit-stratified-map-system-naturality}
    for every $\ell\geq0$ and every monotone map $\alpha\colon[\ell]\to[m]$, $\Phi_{\alpha^*\tau}=\Phi_\tau\circ(\id_{\R^n}\times\abs{\alpha})$ as maps into $X_{q_m}$;
  \item\ilb{item:exit-stratified-map-system-dimension}
    for every $(z,t)\in\R^n\times\abs{\Delta^m}$, $d_{q_m}(\Phi_\tau(z,t))=d_{D(\tau)}(z,t)$;
  \item\ilb{item:exit-stratified-map-system-rows}
    for every $0\leq j\leq m$, $\Phi_\tau(\R^n\times\Row_j^m)\subseteq X_{q_j}$;
  \item\ilb{item:exit-stratified-map-system-vertices}
    for every $q\in\mathcal Q$, the vertex map $\Phi_{(q)}\colon(\R^n,D(q))\to(X_q,d_q)$ induces a categorical equivalence $\Exit(\Phi_{(q)})\colon\Exit(\R^n,D(q))\xrightarrow{\simeq}\Exit(X_q)$.
\end{enumerate}
\end{definition}

\begin{lemma}[Ambient diagrams of a box chain agree on its boxes]
\label{lem:exit-box-chain-ambient}
Let $n\geq1$, let $\mathcal Q$ be a finite poset, and let $\tau\colon N_{\mathrm{semi}}(\mathcal Q)\to(\sNest_{0,\bullet})_0$ be a strict semi-simplicial map with $\tau(q)=(B_q,E_q)$ (\lk{definition.17.1.21}{Definition\nobreakspace 17.1.21\null }).
Then every $E_q$ is a normal family on $B_q$ (\lk{definition.17.1.5}{Definition\nobreakspace 17.1.5\null }).
Its outward continuation $Y_q=\operatorname{ext}(E_q)\in\Past(\FlagR{n})$ (\lk{construction.17.1.12}{Construction\nobreakspace 17.1.12\null }, \lk{section*.2072}{Lemma\nobreakspace 17.1.14\null \nobreakspace\textup{{\textup  {(ii)}}\null }}) is the \emph{ambient diagram} at $q$.
For all $q\leq q'$ in $\mathcal Q$:
\begin{enumerate}[label=\textup{(\roman*)}]
  \item\ilb{item:exit-box-chain-ambient-collared}
    the box $B_q$ is collared in $Y_{q'}$;
  \item\ilb{item:exit-box-chain-ambient-agree}
    for every continuous map $f$ into $\operatorname{int}(B_q)$, $f^*Y_q=f^*Y_{q'}$, and $d_{Y_q}|_{\operatorname{int}(B_q)}=d_{Y_{q'}}|_{\operatorname{int}(B_q)}$ (\lk{notation.20.3.2}{Notation\nobreakspace 20.3.2\null }).
\end{enumerate}
Consequently, there exists $\eta\in(0,1)$, smaller than $\tfrac14$ of every side length of every $B_q$, such that $B_q$ is collared in $Y_{q'}$ with width $\eta$ whenever $q\leq q'$ and $B_q^{+\eta}\subseteq\operatorname{int}(B_{q'}^{-\eta})$ whenever $q<q'$.
\end{lemma}
\begin{proof}[prf:exit-box-chain-ambient]
Let $q\in\mathcal Q$.
The coordinatewise increasing affine map $D^n\to B_q$ is a chart of $B_q$, so $E_q$ is a normal family on $B_q$ (\lk{lemma.17.1.22}{Lemma\nobreakspace 17.1.22\null }, \lk{definition.17.1.20}{Definition\nobreakspace 17.1.20\null }).
Its continuation $Y_q=\operatorname{ext}(E_q)$ agrees with $E_q$ on $\operatorname{int}(B_q)$, and $B_q$ is collared in $Y_q$ (\lk{section*.2068}{Lemma\nobreakspace 17.1.13\null \nobreakspace\textup{{\textup  {(i)}}\null }}, \lk{section*.2072}{Lemma\nobreakspace 17.1.14\null \nobreakspace\textup{{\textup  {(ii)}}\null }}).

Let $q<q'$ in $\mathcal Q$.
Since $\tau(q<q')\in(\sNest_{0,1})_0$ has faces $\tau(q)$ and $\tau(q')$, we have $\tau(q<q')=((B_q\boxin B_{q'}),E_{q'})$ and $E_q=E_{q'}\|_{B_q}$ (\lk{lemma.17.1.30}{Lemma\nobreakspace 17.1.30\null }).
By \lk{section*.2088}{Lemma\nobreakspace 17.1.29\null \nobreakspace\textup{{\textup  {(i)}}\null }}, $B_q$ is collared in $E_{q'}$.
Since $Y_{q'}$ agrees with $E_{q'}$ on $\operatorname{int}(B_{q'})\supseteq B_q$, $B_q$ is collared in $Y_{q'}$ (\lk{definition.17.1.6}{Definition\nobreakspace 17.1.6\null }), proving~\lk{section*.2450}{\textup{{\textup  {(i)}}\null }}.

For all $q\leq q'$, writing $\iota_q\colon\operatorname{int}(B_q)\hookrightarrow\R^n$ for the inclusion, both $\iota_q^*Y_q$ and $\iota_q^*Y_{q'}$ (\lk{definition.13.2.9}{Definition\nobreakspace 13.2.9\null }) partition $\operatorname{int}(B_q)$ into the connected components of the sets $A\cap\operatorname{int}(B_q)$ ($A\in E_{q'}$), because the face refinement of $E_q$ does not meet $\operatorname{int}(B_q)$ and $Y_{q'}$ agrees with $E_{q'}$ on $\operatorname{int}(B_{q'})\supseteq\operatorname{int}(B_q)$.
Therefore, for every continuous map $f$ into $\operatorname{int}(B_q)$, \lk{section*.1381}{Lemma\nobreakspace 13.3.3\null \nobreakspace\textup{{\textup  {(i)}}\null }} gives $f^*Y_q=f^*(\iota_q^*Y_q)=f^*(\iota_q^*Y_{q'})=f^*Y_{q'}$.
Moreover, each piece of this common partition is an open subset both of a stratum of $Y_q$ and of a stratum of $Y_{q'}$, so $d_{Y_q}|_{\operatorname{int}(B_q)}=d_{Y_{q'}}|_{\operatorname{int}(B_q)}$, proving~\lk{section*.2451}{\textup{{\textup  {(ii)}}\null }}.
Since $\mathcal Q$ is finite and $B_q\boxin B_{q'}$ for all $q<q'$, a width $\eta\in(0,1)$ with the stated properties exists.
\end{proof}

\begin{construction}[Collar-stretch diagrams of strict box chains]
\label{con:exit-collar-stretch}
Let $n\geq1$, let $\mathcal Q$ be a finite poset, and let $\tau\colon N_{\mathrm{semi}}(\mathcal Q)\to(\sNest_{0,\bullet})_0$ be a strict semi-simplicial map with $\tau(q)=(B_q,E_q)$ (\lk{definition.17.1.21}{Definition\nobreakspace 17.1.21\null }).
\begin{enumerate}[label=\textup{(\arabic*)}]
  \item\ilb{item:exit-collar-stretch-setup}
    \emph{Ambient diagrams and collar width.}
    For every $q\in\mathcal Q$, let $Y_q=\operatorname{ext}(E_q)\in\Past(\FlagR{n})$ be the ambient diagram at $q$, and fix $\eta\in(0,1)$ as in \lk{lemma.20.4.8}{Lemma\nobreakspace 20.4.8\null }.
  \item\ilb{item:exit-collar-stretch-charts}
    \emph{Box charts.}
    For every $q\in\mathcal Q$, write $B_q=\prod_{i=1}^n[a_{q,i},b_{q,i}]$, and apply \lk{construction.19.5.6}{Construction\nobreakspace 19.5.6\null } to $(B_q,\eta)$ to obtain the shrunk boxes $B_q^-=B_q^{-\eta/2}$ and $N_q=B_q^{-\eta/8}$, the box chart $\chi_q=\chi_{B_q,\eta}\colon\R^n\to\operatorname{int}(B_q)$, and the displacements $\bar\delta_{q,i}=\bar\delta_{B_q,\eta,i}\colon\R\to[-\infty,\infty]$ ($1\leq i\leq n$).
  \item\ilb{item:exit-collar-stretch-lengths}
    \emph{Stretch lengths.}
    Define $\lambda\colon[0,1]\to[0,\infty]$ by $\lambda(0)=\infty$, by $\lambda(\tfrac1m)=m-1$ for every integer $m\geq1$, and affinely on each interval $[\tfrac1{m+1},\tfrac1m]$ ($m\geq1$).
    For every $m\geq0$, every $\gamma=(q_0\leq\cdots\leq q_m)\in N(\mathcal Q)_m$, and every $t\in\abs{\Delta^m}$, write $\operatorname{supp}_\gamma(t)=\{q_j:t_j>0\}$ for the \emph{support}, and for every $c\in\mathcal Q$, set
    \[
      w_t^{\geq}(c)=\sum_{j:\,q_j\geq c}t_j,
      \qquad
      w_t^{>}(c)=\sum_{j:\,q_j>c}t_j.
    \]
    For every $c\in\operatorname{supp}_\gamma(t)$, define the \emph{stretch length}
    \[
      \ell_c(t)=\lambda\bigl(w_t^{>}(c)\bigr)-\lambda\bigl(w_t^{\geq}(c)\bigr)\in[0,\infty].
    \]
  \item\ilb{item:exit-collar-stretch-map}
    \emph{The collar stretch.}
    For every $m\geq0$ and every $\gamma=(q_0\leq\cdots\leq q_m)\in N(\mathcal Q)_m$, put $\Omega_\gamma=\bigcup_{j=0}^m\operatorname{int}(B_{q_j})\times\Row_j^m\subseteq\operatorname{int}(B_{q_m})\times\abs{\Delta^m}$.
    For $0\leq\ell\leq\infty$ and $u\in[-\infty,\infty]$, put $\clamp_{[-\ell,\ell]}(u)=\max\{-\ell,\min\{\ell,u\}\}$.
    Define $S_\gamma\colon\Omega_\gamma\to\R^n\times\abs{\Delta^m}$ by $S_\gamma(y,t)=(S_{\gamma,t}(y),t)$, where for every $1\leq i\leq n$,
    \[
      S_{\gamma,t}(y)_i=y_i+\sum_{c\in\operatorname{supp}_\gamma(t)}\clamp_{[-\ell_c(t),\ell_c(t)]}\bigl(\bar\delta_{c,i}(y_i)\bigr).
    \]
\end{enumerate}
\end{construction}

On the row $\Row_j^m$, the length $\ell_{q_j}(t)$ is infinite, so the summand of $q_j$ undoes the box chart $\chi_{q_j}$.
For $c<q_j$ in the support, the length $\ell_c(t)$ is finite, and the summand of $c$ moves every coordinate beyond the corresponding interval of $B_c$ outward by $\ell_c(t)$.
On an edge $(q<q')$, $\ell_q(t)=\lambda(t_1)$ tends to $\infty$ as $t_1\to0$, which makes the edge a zoom (\lk{section*.2462}{Lemma\nobreakspace 20.4.12\null \nobreakspace\textup{{\textup  {(iii)}}\null }}).

\begin{lemma}[Collar stretches are inverse to PL flag isomorphisms]
\label{lem:exit-collar-stretch-flag}
Keep the notation of \lk{construction.20.4.9}{Construction\nobreakspace 20.4.9\null }.
For every $m\geq0$ and every $\gamma=(q_0\leq\cdots\leq q_m)\in N(\mathcal Q)_m$, the map $S_\gamma\colon\Omega_\gamma\to\R^n\times\abs{\Delta^m}$ is a PL homeomorphism over $\abs{\Delta^m}$.
Its inverse $\Phi_\gamma=S_\gamma^{-1}\colon\R^n\times\DSt{m}\xrightarrow{\cong}\Omega_\gamma$ is a PL flag isomorphism over $\DSt{m}$ (\lk{definition.13.2.3}{Definition\nobreakspace 13.2.3\null }) satisfying $\Phi_\gamma(\R^n\times\Row_j^m)=\operatorname{int}(B_{q_j})\times\Row_j^m$ for every $0\leq j\leq m$.

Write $\Phi_{\gamma,t}=\pr_{\R^n}\Phi_\gamma(-,t)$ for $t\in\abs{\Delta^m}$.
Then $\Phi_\gamma^*(Y_{q_m};\Omega_\gamma)$ belongs to $\Past^+(\FlagR{n}\times\DSt{m})$ (\lk{construction.18.1.16}{Construction\nobreakspace 18.1.16\null }), and its component-refined fibre over every $t\in\abs{\Delta^m}$ is the flag-compact partition
\[
  i_t^*\bigl(\Phi_\gamma^*(Y_{q_m};\Omega_\gamma)\bigr)=\Phi_{\gamma,t}^*Y_{q_m},
  \qquad
  d_{\Phi_{\gamma,t}^*Y_{q_m}}(z)=d_{Y_{q_m}}\bigl(\Phi_{\gamma,t}(z)\bigr)\quad(z\in\R^n).
\]
\end{lemma}
\begin{proof}[prf:exit-collar-stretch-flag]
Fix $m\geq0$ and $\gamma=(q_0\leq\cdots\leq q_m)\in N(\mathcal Q)_m$.
By \lk{lemma.19.5.7}{Lemma\nobreakspace 19.5.7\null } and \lk{lemma.20.4.8}{Lemma\nobreakspace 20.4.8\null }, for every $q\in\mathcal Q$ the displacement $\bar\delta_{q,i}$ is nondecreasing, continuous, vanishes on $[a_{q,i}+\tfrac\eta8,b_{q,i}-\tfrac\eta8]$, and is finite on $(a_{q,i},b_{q,i})$; for all $q\leq q'$, $\chi_q^*Y_{q'}=\chi_q^*Y_q=\operatorname{ext}(E_q\|_{B_q^-})\in\Past(\FlagR{n})$; and for all $q<c$, $\bar\delta_{c,i}$ vanishes on a neighbourhood of $[a_{q,i},b_{q,i}]$ and $\chi_c|_{B_q}=\id_{B_q}$.

\emph{Step~1: $S_\gamma$ is a bijection over $\abs{\Delta^m}$ preserving rows.}
For every $0\leq j\leq m$ and every $t\in\Row_j^m$, put $c^0=q_j$.
For every $1\leq i\leq n$, $S_{\gamma,t}(y)_i$ depends only on $y_i$ and is the sum of $y_i+\bar\delta_{c^0,i}(y_i)=(\chi_{c^0})_i^{-1}(y_i)$ and the functions $\clamp_{[-\ell_c(t),\ell_c(t)]}\circ\bar\delta_{c,i}$ for $c\in\operatorname{supp}_\gamma(t)$ with $c<c^0$.
For such $c$ we have $w_t^{>}(c)\geq t_j>0$, so $\ell_c(t)<\infty$.
The first summand is a strictly increasing homeomorphism $(a_{c^0,i},b_{c^0,i})\to\R$, and by \lk{section*.2372}{Lemma\nobreakspace 19.5.7\null \nobreakspace\textup{{\textup  {(i)}}\null }} each remaining summand is nondecreasing, continuous, and bounded.
Hence $S_{\gamma,t}$ is a coordinatewise strictly increasing bijection $\operatorname{int}(B_{c^0})\to\R^n$, so $S_\gamma$ is a bijection over $\abs{\Delta^m}$ whose inverse $\Phi_\gamma$ satisfies $\Phi_\gamma(\R^n\times\Row_j^m)=\operatorname{int}(B_{q_j})\times\Row_j^m$.

\emph{Step~2: $S_\gamma$ is continuous and PL.}
Fix $(y^0,t^0)\in\Omega_\gamma$ with $t^0\in\Row_j^m$, and put $c^0=q_j$.
Choose a compact neighbourhood $C\subseteq\operatorname{int}(B_{c^0})$ of $y^0$, and let $M=\max_{1\leq i\leq n}\max_{y\in C}\abs{\bar\delta_{c^0,i}(y_i)}$.
Since $t^0_s=0$ for $s>j$, we have $w_{t^0}^{>}(c^0)=0$ and $w_{t^0}^{\geq}(c^0)\geq t^0_j>0$.
Because $\lambda$ is continuous on $(0,1]$ with $\lim_{s\to0^+}\lambda(s)=\infty$, there exists a neighbourhood $V$ of $t^0$ in $\abs{\Delta^m}$ such that every $t\in V$ satisfies $t_j>0$, $\operatorname{supp}_\gamma(t^0)\subseteq\operatorname{supp}_\gamma(t)$, $w_t^{\geq}(c^0)>0$, and $\ell_{c^0}(t)\geq M$.
In particular, $C\times V\subseteq\Omega_\gamma$ because $V\subseteq\bigcup_{s\geq j}\Row_s^m$ and $\operatorname{int}(B_{c^0})\subseteq\operatorname{int}(B_{q_s})$ for $s\geq j$.
On $C\times V$, we inspect each summand of $S_{\gamma,t}(y)_i$:
\begin{enumerate}[label=\textup{(\arabic*)}]
  \item for $c\in\operatorname{supp}_\gamma(t)$ with $c>c^0$, the summand vanishes by \lk{section*.2374}{Lemma\nobreakspace 19.5.7\null \nobreakspace\textup{{\textup  {(iii)}}\null }} because $y_i\in(a_{c^0,i},b_{c^0,i})$;
  \item the summand for $c=c^0$ equals $\bar\delta_{c^0,i}(y_i)$ because $\abs{\bar\delta_{c^0,i}(y_i)}\leq M\leq\ell_{c^0}(t)$;
  \item for every $c<c^0$ in $\{q_0,\ldots,q_m\}$, we have $w_t^{>}(c)\geq w_t^{\geq}(c^0)>0$, so $\widetilde\ell_c(t):=\lambda(w_t^{>}(c))-\lambda(w_t^{\geq}(c))$ is a locally finite PL function on $V$, equal to $\ell_c(t)$ if $c\in\operatorname{supp}_\gamma(t)$ and to $0$ otherwise.
\end{enumerate}
Hence on $C\times V$, summing over the distinct elements $c<c^0$ of $\{q_0,\ldots,q_m\}$,
\[
  S_{\gamma,t}(y)_i=(\chi_{c^0})_i^{-1}(y_i)+\sum_{c<c^0}\clamp_{[-\widetilde\ell_c(t),\widetilde\ell_c(t)]}\bigl(\bar\delta_{c,i}(y_i)\bigr).
\]
Fix $(y^1,t^1)\in C\times V$ and $c<c^0$; then $\widetilde\ell_c$ is locally bounded near $t^1$.
If $y^1_i\geq b_{c,i}$, then $\lim_{y\to b_{c,i}^-}\bar\delta_{c,i}(y)=+\infty$ implies $\bar\delta_{c,i}(y_i)>\widetilde\ell_c(t)$ on a neighbourhood of $(y^1,t^1)$, where the summand equals $\widetilde\ell_c(t)$.
If $y^1_i\leq a_{c,i}$, then $\lim_{y\to a_{c,i}^+}\bar\delta_{c,i}(y)=-\infty$ implies $\bar\delta_{c,i}(y_i)<-\widetilde\ell_c(t)$ on a neighbourhood of $(y^1,t^1)$, where the summand equals $-\widetilde\ell_c(t)$.
If $a_{c,i}<y^1_i<b_{c,i}$, then $\bar\delta_{c,i}$ is finite and locally finite PL near $y^1_i$, and so is its clamp at $\pm\widetilde\ell_c$.
In all three cases every summand is continuous and PL on a compact polyhedral neighbourhood of $(y^1,t^1)$.
Hence $S_\gamma$ is continuous and PL on the open polyhedron $\Omega_\gamma$ (\lk{lemma.11.1.15}{Lemma\nobreakspace 11.1.15\null }, \lk{proposition.A.11.2}{Proposition\nobreakspace A.11.2\null }).

\emph{Step~3: $\Phi_\gamma=S_\gamma^{-1}$ is a PL flag isomorphism onto $\Omega_\gamma$.}
Fix $0\leq j\leq m$ and $(z^0,t^0)\in\R^n\times\Row_j^m$, put $y^0=\Phi_{\gamma,t^0}(z^0)\in\operatorname{int}(B_{q_j})$, and write $\mathbf 1=(1,\ldots,1)\in\R^n$.
For small $\varepsilon>0$, we have $(y^0\pm\varepsilon\mathbf 1,t^0)\in\Omega_\gamma$ and, for every $1\leq i\leq n$, $S_{\gamma,t^0}(y^0-\varepsilon\mathbf 1)_i<z^0_i<S_{\gamma,t^0}(y^0+\varepsilon\mathbf 1)_i$.
Since $\Omega_\gamma$ is open in $\R^n\times\abs{\Delta^m}$ and $S_\gamma$ is continuous, the same inequalities hold for $(z,t)$ near $(z^0,t^0)$.
Because $S_{\gamma,t}$ is coordinatewise strictly increasing, this forces $\abs{\Phi_{\gamma,t}(z)_i-y^0_i}<\varepsilon$ for every $1\leq i\leq n$, so $\Phi_\gamma$ is continuous and $S_\gamma$ is a homeomorphism.
Since $S_\gamma$ is a PL homeomorphism, its inverse $\Phi_\gamma$ is PL (\lk{section*.1247}{Lemma\nobreakspace 11.1.17\null \nobreakspace\textup{{\textup  {(i)}}\null }}).
Hence $\Phi_\gamma$ is PL (\lk{definition.11.1.6}{Definition\nobreakspace 11.1.6\null }, \lk{definition.11.1.7}{Definition\nobreakspace 11.1.7\null }).
Since $\Phi_\gamma$ is coordinatewise and strictly increasing in each coordinate, it is a PL flag isomorphism over $\DSt{m}$ onto $\Omega_\gamma$ (\lk{definition.13.2.3}{Definition\nobreakspace 13.2.3\null }).

\emph{Step~4: $\Phi_\gamma^*(Y_{q_m};\Omega_\gamma)$ is an escape family with the stated fibres and dimensions.}
Fix $0\leq j\leq m$ and $t\in\Row_j^m$, and put $c^0=q_j$.
The composite $h=S_{\gamma,t}\circ\chi_{c^0}$ is a coordinatewise strictly increasing PL bijection of $\R^n$, hence a PL flag homeomorphism, with $\Phi_{\gamma,t}=\chi_{c^0}\circ h^{-1}$.
By \lk{section*.1381}{Lemma\nobreakspace 13.3.3\null \nobreakspace\textup{{\textup  {(i)}}\null }}, \lk{section*.2451}{Lemma\nobreakspace 20.4.8\null \nobreakspace\textup{{\textup  {(ii)}}\null }}, and \lk{section*.2373}{Lemma\nobreakspace 19.5.7\null \nobreakspace\textup{{\textup  {(ii)}}\null }}, $\Phi_{\gamma,t}^*Y_{q_m}=(h^{-1})^*(\chi_{c^0}^*Y_{q_m})=(h^{-1})^*(\chi_{c^0}^*Y_{c^0})$.
The PL flag homeomorphism $h^{-1}$ carries this partition to $\chi_{c^0}^*Y_{c^0}\in\Past(\FlagR{n})$, so it is flag-compact (\lk{definition.13.6.3}{Definition\nobreakspace 13.6.3\null }).
Because $\Omega_\gamma$ is row-constant with open sets $U_j=\operatorname{int}(B_{q_j})$, \lk{lemma.18.1.17}{Lemma\nobreakspace 18.1.17\null } places $\Phi_\gamma^*(Y_{q_m};\Omega_\gamma)$ in $\Past^+(\FlagR{n}\times\DSt{m})$ with fibres $i_t^*(\Phi_\gamma^*(Y_{q_m};\Omega_\gamma))=\Phi_{\gamma,t}^*Y_{q_m}$.
Finally, for every $z\in\R^n$, $\Phi_{\gamma,t}$ maps the stratum of $\Phi_{\gamma,t}^*Y_{q_m}$ containing $z$ homeomorphically onto an open subset of the stratum of $Y_{q_m}$ containing $\Phi_{\gamma,t}(z)$, so $d_{\Phi_{\gamma,t}^*Y_{q_m}}(z)=d_{Y_{q_m}}(\Phi_{\gamma,t}(z))$ (\lk{notation.20.3.2}{Notation\nobreakspace 20.3.2\null }).
\end{proof}

\begin{definition}[The collar-stretch diagram and its core-chain lift]
\label{def:exit-collar-stretch-diagram}
Keep the notation of \lk{construction.20.4.9}{Construction\nobreakspace 20.4.9\null } and \lk{lemma.20.4.10}{Lemma\nobreakspace 20.4.10\null }.
\begin{enumerate}[label=\textup{(\arabic*)}]
  \item\ilb{item:exit-collar-stretch-diagram-family}
    For every $m\geq0$ and every $\gamma=(q_0\leq\cdots\leq q_m)\in N(\mathcal Q)_m$, define
    \[
      D^{\mathrm{st}}(\gamma)=\Phi_\gamma^*(Y_{q_m};\Omega_\gamma)\in\Past^+(\FlagR{n}\times\DSt{m}).
    \]
  \item\ilb{item:exit-collar-stretch-diagram-lift}
    For every $k\geq0$ and every nondegenerate chain $\gamma=(c_0<\cdots<c_k)\in N_{\mathrm{semi}}(\mathcal Q)_k$, set $\mathbf B_\gamma^-=(B_{c_0}^-\boxin\cdots\boxin B_{c_k}^-)$, and define
    \[
      \tau^-(\gamma)=\bigl(\mathbf B_\gamma^-,\,E_{c_k}\|_{B_{c_k}^-}\bigr),
      \qquad
      \operatorname{lift}_\tau(\gamma)=\bigl(\mathbf B_\gamma^-,\,D^{\mathrm{st}}(\gamma)\bigr).
    \]
\end{enumerate}
\end{definition}

\needspace{4\baselineskip}
\begin{lemma}[Collar stretches form a strict diagram of inert escape families]
\label{lem:exit-collar-stretch}
Keep the notation of \lk{construction.20.4.9}{Construction\nobreakspace 20.4.9\null } and \lk{definition.20.4.11}{Definition\nobreakspace 20.4.11\null }.
\begin{enumerate}[label=\textup{(\roman*)}]
  \item\ilb{item:exit-collar-stretch-strict-map}
    For every $m\geq0$ and every $\gamma\in N(\mathcal Q)_m$, we have $D^{\mathrm{st}}(\gamma)\in\Esc^{\Inert}_{m,0}$ (\lk{definition.20.4.1}{Definition\nobreakspace 20.4.1\null }), and $D^{\mathrm{st}}\colon N(\mathcal Q)\to\Esc^{\Inert}_{\bullet,0}$ is a strict map of simplicial sets (\lk{section*.2442}{Lemma\nobreakspace 20.4.4\null \nobreakspace\textup{{\textup  {(i)}}\null }}).
  \item\ilb{item:exit-collar-stretch-naturality}
    For all $m,\ell\geq0$, every $\gamma\in N(\mathcal Q)_m$, every monotone map $\alpha\colon[\ell]\to[m]$, and every $t'\in\abs{\Delta^\ell}$, we have $\Phi_{\alpha^*\gamma,t'}=\Phi_{\gamma,\abs{\alpha}(t')}$ and $D^{\mathrm{st}}(\alpha^*\gamma)=\abs{\alpha}^*D^{\mathrm{st}}(\gamma)$ (\lk{definition.13.3.2}{Definition\nobreakspace 13.3.2\null }).
  \item\ilb{item:exit-collar-stretch-zooms}
    For every $q\in\mathcal Q$, $D^{\mathrm{st}}((q))=\chi_q^*Y_q=\operatorname{ext}(E_q\|_{B_q^-})\in\Past(\FlagR{n})$.
    Let $q<q'$ in $\mathcal Q$, and identify $\abs{\Delta^1}$ with $[0,1]$ via $t=(1-t_1,t_1)\mapsto t_1$.
    Define
    \[
      \varphi\colon\R^n\times(0,1]\longrightarrow\R^n,
      \qquad
      \varphi(x,t_1)=\chi_{q'}^{-1}\bigl(\Phi_{(q<q'),t}(x)\bigr).
    \]
    Then:
    \begin{enumerate}[label=\textup{(\alph*)}]
      \item $\chi_q$ is an admissible PL flag chart of $\chi_{q'}^*Y_{q'}$ (\lk{definition.18.3.1}{Definition\nobreakspace 18.3.1\null });
      \item $\varphi\in\mathcal Z_1(\chi_q)_0$ (\lk{definition.18.3.2}{Definition\nobreakspace 18.3.2\null });
      \item $D^{\mathrm{st}}((q<q'))=Z(\chi_q,\varphi)$ is the zoom of $\chi_{q'}^*Y_{q'}$ (\lk{definition.18.4.4}{Definition\nobreakspace 18.4.4\null }).
    \end{enumerate}
\end{enumerate}
\end{lemma}
\begin{proof}[prf:exit-collar-stretch]
We establish~\lk{section*.2461}{\textup{{\textup  {(ii)}}\null }} and~\lk{section*.2462}{\textup{{\textup  {(iii)}}\null }} first, then deduce~\lk{section*.2460}{\textup{{\textup  {(i)}}\null }}.

\emph{Assertion~\lk{section*.2461}{\textup{{\textup  {(ii)}}\null }}.}
Fix $m,\ell\geq0$, $\gamma=(q_0\leq\cdots\leq q_m)\in N(\mathcal Q)_m$, a monotone map $\alpha\colon[\ell]\to[m]$, and $t'\in\abs{\Delta^\ell}$.
Set $t=\abs{\alpha}(t')$, so that $t_j=\sum_{\alpha(a)=j}t'_a$ (\lk{definition.11.4.4}{Definition\nobreakspace 11.4.4\null }).
The vertices of $\alpha^*\gamma$ are $q_{\alpha(a)}$ ($0\leq a\leq\ell$), so $\operatorname{supp}_{\alpha^*\gamma}(t')=\operatorname{supp}_\gamma(t)$ and the weights $w^{\geq}(c)$ and $w^{>}(c)$ of $t'$ for $\alpha^*\gamma$ equal those of $t$ for $\gamma$.
Hence the stretch lengths agree, giving $S_{\alpha^*\gamma,t'}=S_{\gamma,t}$ and $\Phi_{\alpha^*\gamma,t'}=\Phi_{\gamma,t}$.
For every $0\leq a\leq\ell$, we have $\abs{\alpha}(\Row_a^\ell)\subseteq\Row_{\alpha(a)}^m$ (\lk{lemma.11.4.9}{Lemma\nobreakspace 11.4.9\null }).
By \lk{definition.13.3.2}{Definition\nobreakspace 13.3.2\null }, the base change $\abs{\alpha}^*D^{\mathrm{st}}(\gamma)$ is, over $\Row_a^\ell$, the component pullback of $D^{\mathrm{st}}(\gamma)$ along $\id_{\R^n}\times\abs{\alpha}|_{\Row_a^\ell}$.
By \lk{section*.1381}{Lemma\nobreakspace 13.3.3\null \nobreakspace\textup{{\textup  {(i)}}\null }}, this is the component pullback of $Y_{q_m}$ along
\[
  f_a=\pr_{\R^n}\circ\Phi_\gamma\circ(\id_{\R^n}\times\abs{\alpha})\big|_{\R^n\times\Row_a^\ell}
  =\pr_{\R^n}\circ\Phi_{\alpha^*\gamma}\big|_{\R^n\times\Row_a^\ell}.
\]
Writing $q'=q_{\alpha(\ell)}$ for the top vertex of $\alpha^*\gamma$, \lk{lemma.20.4.10}{Lemma\nobreakspace 20.4.10\null } gives $f_a(\R^n\times\Row_a^\ell)\subseteq\operatorname{int}(B_{q_{\alpha(a)}})\subseteq\operatorname{int}(B_{q'})$.
Since $q'\leq q_m$, \lk{section*.2451}{Lemma\nobreakspace 20.4.8\null \nobreakspace\textup{{\textup  {(ii)}}\null }} gives $f_a^*Y_{q_m}=f_a^*Y_{q'}$, which is $D^{\mathrm{st}}(\alpha^*\gamma)$ over $\Row_a^\ell$ (\lk{construction.18.1.16}{Construction\nobreakspace 18.1.16\null }).
Thus $\abs{\alpha}^*D^{\mathrm{st}}(\gamma)=D^{\mathrm{st}}(\alpha^*\gamma)$.

\emph{Assertion~\lk{section*.2462}{\textup{{\textup  {(iii)}}\null }}.}
For every $q\in\mathcal Q$, $\operatorname{supp}_{(q)}(e_0)=\{q\}$ and $S_{(q)}(y)_i=(\chi_q)_i^{-1}(y_i)$ ($1\leq i\leq n$), so $\Phi_{(q)}=\chi_q$ and $D^{\mathrm{st}}((q))=\chi_q^*Y_q=\operatorname{ext}(E_q\|_{B_q^-})$ by \lk{section*.2373}{Lemma\nobreakspace 19.5.7\null \nobreakspace\textup{{\textup  {(ii)}}\null }}.

Let $q<q'$ in $\mathcal Q$, and identify $\abs{\Delta^1}$ with $[0,1]$ via $t=(1-t_1,t_1)\mapsto t_1$.
At $t_1=0$, $\Phi_{(q<q'),t}=\chi_q$.
For $t_1\in(0,1)$, $\operatorname{supp}_{(q<q')}(t)=\{q,q'\}$ and $\ell_q(t)=\lambda(t_1)-\lambda(1)=\lambda(t_1)$; at $t_1=1$, $\operatorname{supp}_{(q<q')}(t)=\{q'\}$ and $\lambda(1)=0$.
Hence for every $t_1\in(0,1]$, every $y\in\operatorname{int}(B_{q'})$, and every $1\leq i\leq n$,
\[
  S_{(q<q'),t}(y)_i=(\chi_{q'})_i^{-1}(y_i)+\clamp_{[-\lambda(t_1),\lambda(t_1)]}\bigl(\bar\delta_{q,i}(y_i)\bigr).
\]
By \lk{lemma.20.4.10}{Lemma\nobreakspace 20.4.10\null }, $(x,t_1)\mapsto(\varphi(x,t_1),t_1)$ is a PL flag homeomorphism of $\R^n\times(0,1]$ over $(0,1]$.
At $t_1=1$, $\lambda(1)=0$ gives $\Phi_{(q<q'),t}=\chi_{q'}$ and hence $\varphi(-,1)=\id_{\R^n}$.
Let $C\subseteq\R^n$ be nonempty and compact, and let $M=\max_{1\leq i\leq n}\max_{y\in\chi_q(C)}\abs{\bar\delta_{q,i}(y_i)}$.
If $t_1\in(0,1]$ satisfies $\lambda(t_1)\geq M$ and $x\in C$, then $y=\chi_q(x)\in\operatorname{int}(B_q)$ satisfies $\chi_{q'}^{-1}(y)=y$ by \lk{section*.2374}{Lemma\nobreakspace 19.5.7\null \nobreakspace\textup{{\textup  {(iii)}}\null }}, and
\[
  S_{(q<q'),t}(y)_i=y_i+\bigl((\chi_q)_i^{-1}(y_i)-y_i\bigr)=x_i.
\]
Hence $\Phi_{(q<q'),t}(x)=\chi_q(x)$ and $\varphi(x,t_1)=\chi_{q'}^{-1}(\chi_q(x))=\chi_q(x)$ for all sufficiently small $t_1>0$.
Thus $\varphi\in\mathcal Z_1(\chi_q)_0$, proving~\textup{(b)}.
By \lk{section*.2374}{Lemma\nobreakspace 19.5.7\null \nobreakspace\textup{{\textup  {(iii)}}\null }}, $\chi_{q'}\circ\chi_q=\chi_q$, so $\chi_q^*(\chi_{q'}^*Y_{q'})=\chi_q^*Y_{q'}=\chi_q^*Y_q\in\Past(\FlagR{n})$ (\lk{section*.1381}{Lemma\nobreakspace 13.3.3\null \nobreakspace\textup{{\textup  {(i)}}\null }}, \lk{section*.2451}{Lemma\nobreakspace 20.4.8\null \nobreakspace\textup{{\textup  {(ii)}}\null }}, \lk{section*.2373}{Lemma\nobreakspace 19.5.7\null \nobreakspace\textup{{\textup  {(ii)}}\null }}), proving~\textup{(a)}.
By \lk{construction.18.3.3}{Construction\nobreakspace 18.3.3\null }, $\Phi_{(q<q')}=(\chi_{q'}\times\id_{\abs{\Delta^1}})\circ\Phi_\varphi$ and $(\chi_{q'}\times\id_{\abs{\Delta^1}})^{-1}(\Omega_{(q<q')})=\Omega_{\chi_q}$.
Hence \lk{section*.1381}{Lemma\nobreakspace 13.3.3\null \nobreakspace\textup{{\textup  {(i)}}\null }} and \lk{lemma.18.3.10}{Lemma\nobreakspace 18.3.10\null } give
\[
  D^{\mathrm{st}}\bigl((q<q')\bigr)=\Phi_\varphi^*\bigl(\chi_{q'}^*Y_{q'};\Omega_{\chi_q}\bigr)=Z(\chi_q,\varphi),
\]
proving~\textup{(c)}.

\emph{Assertion~\lk{section*.2460}{\textup{{\textup  {(i)}}\null }}.}
Let $m\geq0$ and $\gamma=(q_0\leq\cdots\leq q_m)\in N(\mathcal Q)_m$.
For all $0\leq r\leq s\leq m$, \lk{section*.2461}{\textup{{\textup  {(ii)}}\null }} identifies the edge restriction $\abs{\iota_{r,s}}^*D^{\mathrm{st}}(\gamma)$ with $D^{\mathrm{st}}((q_r\leq q_s))$.
If $q_r<q_s$, this is a zoom by~\lk{section*.2462}{\textup{{\textup  {(iii)}}\null }}, hence inert (\lk{section*.2284}{Definition\nobreakspace 18.4.5\null \nobreakspace\textup{{\textup  {(2)}}\null }}).
If $q_r=q_s$, then $(q_r\leq q_s)=s_0((q_r))$, and the edge restriction is the degenerate edge $s_0(\chi_{q_r}^*Y_{q_r})$.
Its vertex $\chi_{q_r}^*Y_{q_r}$ lies in $\Esc^{\Inert}_{0,0}$ (\lk{lemma.20.4.5}{Lemma\nobreakspace 20.4.5\null }), so the edge is inert (\lk{section*.2442}{Lemma\nobreakspace 20.4.4\null \nobreakspace\textup{{\textup  {(i)}}\null }}).
Hence $D^{\mathrm{st}}(\gamma)\in\Esc^{\Inert}_{m,0}$, and by~\lk{section*.2461}{\textup{{\textup  {(ii)}}\null }} and \lk{section*.2442}{Lemma\nobreakspace 20.4.4\null \nobreakspace\textup{{\textup  {(i)}}\null }}, $D^{\mathrm{st}}\colon N(\mathcal Q)\to\Esc^{\Inert}_{\bullet,0}$ is a strict map of simplicial sets.
\end{proof}

\begin{lemma}[Collar stretches lift to core chains]
\label{lem:exit-collar-stretch-core-chains}
Keep the notation of \lk{construction.20.4.9}{Construction\nobreakspace 20.4.9\null } and \lk{definition.20.4.11}{Definition\nobreakspace 20.4.11\null }.
Then $\tau^-\colon N_{\mathrm{semi}}(\mathcal Q)\to(\sNest_{0,\bullet})_0$ and $\operatorname{lift}_\tau\colon N_{\mathrm{semi}}(\mathcal Q)\to(\CoreCh_\bullet)_0$ (\lk{definition.19.2.1}{Definition\nobreakspace 19.2.1\null }) are strict semi-simplicial maps satisfying $\pi_{\mathrm{Esc}}\circ\operatorname{lift}_\tau=D^{\mathrm{st}}|_{N_{\mathrm{semi}}(\mathcal Q)}$ and $\pi_{\mathrm{Stair}}\circ\operatorname{lift}_\tau\simeq\iota_{\Inert}\circ\tau^-$ as maps of semi-simplicial spaces into $\Stair(\NestR{n})|_{\Delta_{\inj}^{\op}}$ (\lk{construction.19.2.5}{Construction\nobreakspace 19.2.5\null }).
\end{lemma}
\begin{proof}[prf:exit-collar-stretch-core-chains]
Fix $k\geq0$ and $\gamma=(c_0<\cdots<c_k)\in N_{\mathrm{semi}}(\mathcal Q)_k$.
For every $0\leq r\leq k$ and every $t\in\Delta^{[r,k]}$, we have $t_0=\cdots=t_{r-1}=0$, so every $c\in\operatorname{supp}_\gamma(t)$ satisfies $c\geq c_r$.
For every $y\in N_{c_r}$ and every $c\geq c_r$, we have $\bar\delta_{c,i}(y_i)=0$ for all $1\leq i\leq n$ (for $c=c_r$ by \lk{section*.2372}{Lemma\nobreakspace 19.5.7\null \nobreakspace\textup{{\textup  {(i)}}\null }}, and for $c>c_r$ by \lk{section*.2374}{Lemma\nobreakspace 19.5.7\null \nobreakspace\textup{{\textup  {(iii)}}\null }}).
Hence $S_{\gamma,t}|_{N_{c_r}}=\id_{N_{c_r}}$ and $\Phi_{\gamma,t}|_{N_{c_r}}=\id_{N_{c_r}}$.
Identify the suffix $\Delta^{[r,k]}$ with the directed simplex $\DSt{k-r}$.
By \lk{construction.18.1.16}{Construction\nobreakspace 18.1.16\null }, $D^{\mathrm{st}}(\gamma)$ restricts to $Y_{c_k}|_{\operatorname{int}(N_{c_r})}\times\DSt{k-r}$ on $\operatorname{int}(N_{c_r})\times\DSt{k-r}$.
Relative to the suffix, this domain is an open neighbourhood of the two-sided collar of $B_{c_r}^-$ of width $\tfrac\eta4$ (\lk{section*.2373}{Lemma\nobreakspace 19.5.7\null \nobreakspace\textup{{\textup  {(ii)}}\null }}).
By \lk{section*.2461}{Lemma\nobreakspace 20.4.12\null \nobreakspace\textup{{\textup  {(ii)}}\null }} and \lk{section*.2462}{Lemma\nobreakspace 20.4.12\null \nobreakspace\textup{{\textup  {(iii)}}\null }}, the fibre over $e_r$ is $D^{\mathrm{st}}((c_r))=\operatorname{ext}(E_{c_r}\|_{B_{c_r}^-})$.
The boxes $B_{c_0}^-\boxin\cdots\boxin B_{c_k}^-$ are collared in $Y_{c_k}$ with width $\tfrac\eta2$ (\lk{lemma.20.4.8}{Lemma\nobreakspace 20.4.8\null }, \lk{section*.2373}{Lemma\nobreakspace 19.5.7\null \nobreakspace\textup{{\textup  {(ii)}}\null }}) and strictly nested because $(B_{c_j}^-)^{+\eta/2}=B_{c_j}\subseteq\operatorname{int}(B_{c_{j+1}}^-)$ for $0\leq j<k$.
These facts verify~\textup{(S-Box)}, \textup{(S-Col)} (\lk{section*.2328}{Definition\nobreakspace 19.2.1\null \nobreakspace\textup{\textup  {(S-Col)}\null }}), and~\textup{(S-Esc)} of \lk{definition.19.2.1}{Definition\nobreakspace 19.2.1\null } (\lk{section*.2089}{Lemma\nobreakspace 17.1.29\null \nobreakspace\textup{{\textup  {(ii)}}\null }}), giving $\operatorname{lift}_\tau(\gamma)=(\mathbf B_\gamma^-,D^{\mathrm{st}}(\gamma))\in(\CoreCh_k)_0$ and $\tau^-(\gamma)\in(\sNest_{0,k})_0$.

For every $k'\geq0$ and every injective map $\mu\colon[k']\hookrightarrow[k]$, \lk{section*.2461}{Lemma\nobreakspace 20.4.12\null \nobreakspace\textup{{\textup  {(ii)}}\null }} gives $\mu^*\operatorname{lift}_\tau(\gamma)=\operatorname{lift}_\tau(\mu^*\gamma)$, and face-refined restriction of $E_{c_k}\|_{B_{c_k}^-}$ to $B_{c_{\mu(k')}}^-$ gives $\mu^*\tau^-(\gamma)=\tau^-(\mu^*\gamma)$ because $E_{c_{\mu(k')}}$ is the face-refined restriction of $E_{c_k}$ to $B_{c_{\mu(k')}}$ (\lk{lemma.20.4.8}{Lemma\nobreakspace 20.4.8\null }).
By definition, $\pi_{\mathrm{Esc}}\circ\operatorname{lift}_\tau=D^{\mathrm{st}}|_{N_{\mathrm{semi}}(\mathcal Q)}$.
For all $a,b\geq0$ and every $(\alpha,\beta)\in(\mathrm{St}_k^{\mathrm{semi}})_{a,b}$ (\lk{construction.7.1.34}{Construction\nobreakspace 7.1.34\null }), we have $\abs{\alpha}(\abs{\Delta^a})\subseteq\Delta^{[\beta(b),k]}$ and $B_{c_{\beta(b)}}^-\subseteq\operatorname{int}(N_{c_{\beta(b)}})$, so
\begin{equations*}[rL]
  \mathrm{ev}_{k;(\alpha,\beta)}\bigl(\operatorname{lift}_\tau(\gamma)\bigr)
  &=\Bigl(\bigl(B_{c_{\beta(0)}}^-\boxin\cdots\boxin B_{c_{\beta(b)}}^-\bigr),\\
  &\qquad E_{c_{\beta(b)}}\|_{B_{c_{\beta(b)}}^-}\times\DSt{a}\Bigr).
\end{equations*}
This family of evaluations is the image of $\iota_{\Inert}(\tau^-(\gamma))$ under the restriction equivalence $\Stair(\NestR{n})_k\xrightarrow{\simeq}\Map_{\Fun(\Delta^{\op}\times\Delta_{\inj}^{\op},\Spa)}(\mathrm{St}_k^{\mathrm{semi}},\abs{\sNest})$ of \lk{lemma.17.3.26}{Lemma\nobreakspace 17.3.26\null }.
Since $\pi_{\mathrm{Stair}}$ is formed from these evaluations naturally in $\gamma$ followed by the inverse of that equivalence (\lk{section*.2335}{Construction\nobreakspace 19.2.5\null \nobreakspace\textup{{\textup  {(2)}}\null }}), we obtain $\pi_{\mathrm{Stair}}\circ\operatorname{lift}_\tau\simeq\iota_{\Inert}\circ\tau^-$.
\end{proof}

\begin{lemma}[Nerves of posets are freely generated by nondegenerate chains]
\label{lem:exit-semi-simplicial-nerve}
Let $\mathcal Q$ be a small poset, and let $j\colon\Delta_{\inj}\hookrightarrow\Delta$ be the inclusion.
Then the left Kan extension $j_!N_{\mathrm{semi}}(\mathcal Q)$ of the discrete semi-simplicial nerve of nondegenerate chains in $\mathcal Q$ is equivalent to $N(\mathcal Q)$ in $\Fun(\Delta^{\op},\Spa)$.
Consequently, for every simplicial space $X\in\Fun(\Delta^{\op},\Spa)$, restriction along $N_{\mathrm{semi}}(\mathcal Q)\to j^*N(\mathcal Q)$ is an equivalence of spaces
\[
  \Map_{\Fun(\Delta^{\op},\Spa)}\bigl(N(\mathcal Q),X\bigr)
  \xrightarrow{\;\simeq\;}
  \Map_{\Fun(\Delta_{\inj}^{\op},\Spa)}\bigl(N_{\mathrm{semi}}(\mathcal Q),j^*X\bigr).
\]
\end{lemma}
\begin{proof}[prf:exit-semi-simplicial-nerve]
The left Kan extension along $j^{\op}$ is pointwise: its value at $[m]$ is the colimit of $N_{\mathrm{semi}}(\mathcal Q)$ over the category $([m]\downarrow j)^{\op}$ (\cite[{Variant~7.3.1.5, \href{https://kerodon.net/tag/02YC}{Tag\nobreakspace 02YC}}]{Lur18}, \cite[{Proposition~7.3.5.1, \href{https://kerodon.net/tag/0300}{Tag\nobreakspace 0300}}]{Lur18}).
In $\Delta$, every morphism $f\colon[m]\to[r]$ factors uniquely as a surjection $\sigma\colon[m]\twoheadrightarrow[k]$ followed by an injection $i\colon[k]\hookrightarrow[r]$.
The surjection $\sigma$ determines the connected component of $f$ in $([m]\downarrow j)^{\op}$, and $i$ is the unique morphism $f\to\sigma$ there, so $\sigma$ is a terminal object of its component.
Hence
\[
  \bigl(j_!N_{\mathrm{semi}}(\mathcal Q)\bigr)_m
  \;\simeq\;
  \coprod_{\sigma\colon[m]\twoheadrightarrow[k]}N_{\mathrm{semi}}(\mathcal Q)_k.
\]
The comparison with $N(\mathcal Q)_m$ sends a strict chain at $\sigma$ to its pullback along $\sigma$.
Every weak chain arises uniquely in this way by deleting repeated entries, so the simplicial comparison is a levelwise equivalence.
The mapping-space equivalence follows from the adjunction $j_!\dashv j^*$ (\cite[{Corollary~7.3.6.3, \href{https://kerodon.net/tag/030B}{Tag\nobreakspace 030B}}]{Lur18}).
\end{proof}

\begin{lemma}[Strict box chains induce inert functors]
\label{lem:exit-box-chain-inert-factorization}
Let $n\geq1$, let $\mathcal Q$ be a finite poset, and let $\tau\colon N_{\mathrm{semi}}(\mathcal Q)\to(\sNest_{0,\bullet})_0$ be a strict semi-simplicial map (\lk{definition.17.1.21}{Definition\nobreakspace 17.1.21\null }).
Then the functor $N(\mathcal Q)\to\PastR[+]{n}$, unique up to contractible choice, whose composite with the Escape Comparison equivalence $\PastR[+]{n}\xrightarrow{\simeq}\Stair(\NestR{n})$ (\lk{theorem.19.6.1}{Theorem\nobreakspace 19.6.1\null }) corresponds under \lk{lemma.20.4.14}{Lemma\nobreakspace 20.4.14\null } to $\iota_{\Inert}\circ\tau\colon N_{\mathrm{semi}}(\mathcal Q)\to\Stair(\NestR{n})|_{\Delta_{\inj}^{\op}}$ (\lk{definition.17.3.21}{Definition\nobreakspace 17.3.21\null }) factors through $\mathcal B=(\PastR[+]{n})^{\Inert}$.
\end{lemma}
\begin{proof}[prf:exit-box-chain-inert-factorization]
Every nondegenerate edge of $N(\mathcal Q)$ maps under $\iota_{\Inert}\circ\tau$ into $\NestR{n}[0,1]\to\Stair(\NestR{n})_1$, hence to an inert morphism of $\Stair(\NestR{n})$ (\lk{definition.17.3.21}{Definition\nobreakspace 17.3.21\null }); degenerate edges map to equivalences, which are inert.
Because the Escape Comparison equivalence matches inert morphisms (\lk{theorem.19.6.1}{Theorem\nobreakspace 19.6.1\null }), the induced functor $N(\mathcal Q)\to\PastR[+]{n}$ carries every edge of $N(\mathcal Q)$ into $\mathcal B=(\PastR[+]{n})^{\Inert}$, hence factors through $\mathcal B$.
\end{proof}

\begin{definition}[The functor of a strict box chain]
\label{def:exit-box-chain-functor}
Let $n\geq1$, let $\mathcal Q$ be a finite poset, and let $\tau\colon N_{\mathrm{semi}}(\mathcal Q)\to(\sNest_{0,\bullet})_0$ be a strict semi-simplicial map (\lk{definition.17.1.21}{Definition\nobreakspace 17.1.21\null }).
The \emph{box-chain functor} $D_\tau\colon N(\mathcal Q)\to\mathcal B=(\PastR[+]{n})^{\Inert}$ is the factored functor supplied by \lk{lemma.20.4.15}{Lemma\nobreakspace 20.4.15\null }, unique up to contractible choice.
\end{definition}

\begin{proposition}[Collar stretches present strict box chains]
\label{prop:exit-collar-stretch-presents}
Let $n\geq1$, let $\mathcal Q$ be a finite poset with strict box chain $\tau$, box-chain functor $D_\tau$ (\lk{definition.20.4.16}{Definition\nobreakspace 20.4.16\null }), and strict collar-stretch diagram $D^{\mathrm{st}}\colon N(\mathcal Q)\to\Esc^{\Inert}_{\bullet,0}$ (\lk{construction.20.4.9}{Construction\nobreakspace 20.4.9\null }, \lk{definition.20.4.11}{Definition\nobreakspace 20.4.11\null }), and let $\bar D^{\mathrm{st}}\colon N(\mathcal Q)\to\mathcal B=(\PastR[+]{n})^{\Inert}$ be the induced functor (\lk{section*.2460}{Lemma\nobreakspace 20.4.12\null \nobreakspace\textup{{\textup  {(i)}}\null }}).
Then $\bar D^{\mathrm{st}}\simeq D_\tau$ in $\Fun(N(\mathcal Q),\mathcal B)$.
\end{proposition}
\begin{proof}[prf:exit-collar-stretch-presents]
Let $\Psi\colon\PastR[+]{n}\xrightarrow{\simeq}\Stair(\NestR{n})$ be the Escape Comparison equivalence (\lk{theorem.19.6.1}{Theorem\nobreakspace 19.6.1\null }).
By \lk{lemma.20.4.14}{Lemma\nobreakspace 20.4.14\null }, it suffices to show that the restrictions of $\Psi\circ\bar D^{\mathrm{st}}$ and $\Psi\circ D_\tau$ to $N_{\mathrm{semi}}(\mathcal Q)$ are homotopic.

By \lk{lemma.20.4.13}{Lemma\nobreakspace 20.4.13\null }, the restriction of $\bar D^{\mathrm{st}}$ to $N_{\mathrm{semi}}(\mathcal Q)$ is $\pi_{\mathrm{Esc}}\circ\operatorname{lift}_\tau$.
By \lk{theorem.19.6.1}{Theorem\nobreakspace 19.6.1\null }, the Escape Comparison equivalence restricts on $\Delta_{\inj}^{\op}$ to $\pi_{\mathrm{Stair}}\circ\pi_{\mathrm{Esc}}^{-1}$ (\lk{construction.19.2.5}{Construction\nobreakspace 19.2.5\null }).
Hence the restriction of $\Psi\circ\bar D^{\mathrm{st}}$ is homotopic to $\pi_{\mathrm{Stair}}\circ\operatorname{lift}_\tau$, which is homotopic to $\iota_{\Inert}\circ\tau^-$ by \lk{lemma.20.4.13}{Lemma\nobreakspace 20.4.13\null }.

For every $k\geq0$ and every nondegenerate chain $\gamma=(c_0<\cdots<c_k)\in N_{\mathrm{semi}}(\mathcal Q)_k$, set $\mathbf B_\gamma=(B_{c_0}\boxin\cdots\boxin B_{c_k})$.
By \lk{lemma.20.4.8}{Lemma\nobreakspace 20.4.8\null } and \lk{construction.20.4.9}{Construction\nobreakspace 20.4.9\null }, $\mathbf B_\gamma$ is collared in $Y_{c_k}$ with width $\eta$ and satisfies $B_{c_r}^{+\eta}\subseteq\operatorname{int}(B_{c_{r+1}}^{-\eta})$ for all $0\leq r<k$.
For $c\in\mathcal Q$, let $C_c$ be the moving box $u\mapsto C_c(u)=B_c^{-(1-u)\eta/2}$ over $[0,1]$, so that $C_c(0)=B_c^-$ and $C_c(1)=B_c$.
Since $C_{c_r}(u)\subseteq B_{c_r}\subseteq C_{c_r}(u)^{+\eta/2}$, each $C_{c_r}(u)$ is collared in $Y_{c_k}$ with width $\tfrac\eta2$ (\lk{lemma.17.1.9}{Lemma\nobreakspace 17.1.9\null }), and $C_{c_r}(u)\subseteq B_{c_r}\boxin B_{c_{r+1}}^{-\eta/2}\subseteq C_{c_{r+1}}(u)$.
Hence the linear box expansion
\[
  H_\gamma=\Bigl(\bigl(C_{c_0}\boxin\cdots\boxin C_{c_k}\bigr),\,(Y_{c_k}\times\Delta^1)\|_{C_{c_k}}\Bigr)
\]
(\lk{notation.17.1.16}{Notation\nobreakspace 17.1.16\null }) is a $1$-simplex of $\sNest_{0,k}$ from $\tau^-(\gamma)$ to $\tau(\gamma)$ by \lk{section*.2089}{Lemma\nobreakspace 17.1.29\null \nobreakspace\textup{{\textup  {(ii)}}\null }} and \lk{section*.2072}{Lemma\nobreakspace 17.1.14\null \nobreakspace\textup{{\textup  {(ii)}}\null }}.

We check that $\mu^*H_\gamma=H_{\mu^*\gamma}$ for every injective monotone map $\mu\colon[k']\hookrightarrow[k]$.
Put $c=c_{\mu(k')}$.
By \lk{lemma.17.1.30}{Lemma\nobreakspace 17.1.30\null }, $\mu^*H_\gamma$ and $H_{\mu^*\gamma}$ have the same moving boxes, with last box $C_c$, and their families are $(Y_{c_k}\times\Delta^1)\|_{C_c}$ and $(Y_c\times\Delta^1)\|_{C_c}$.
On $\operatorname{int}\angles{C_c}$ the spatial projection takes values in $\operatorname{int}(B_c)$, so the two families agree there (\lk{section*.2451}{Lemma\nobreakspace 20.4.8\null \nobreakspace\textup{{\textup  {(ii)}}\null }}).
Choose one chart of $C_c$.
The pullbacks of both families along it are normal families on $D^n\times\Delta^1$ (\lk{lemma.17.1.22}{Lemma\nobreakspace 17.1.22\null }), so they have uniform facet collars, and they have the same restriction to the open cube.
They are therefore equal by \lk{lemma.13.8.9}{Lemma\nobreakspace 13.8.9\null }, and so are the two families.

Hence these $1$-simplices define a homotopy $\tau^-\simeq\tau$ of semi-simplicial maps $N_{\mathrm{semi}}(\mathcal Q)\to\abs{\sNest_{0,\bullet}}$, so $\iota_{\Inert}\circ\tau^-\simeq\iota_{\Inert}\circ\tau$, which is the restriction of $\Psi\circ D_\tau$.

Consequently $\bar D^{\mathrm{st}}\simeq D_\tau$ in $\Fun(N(\mathcal Q),\PastR[+]{n})$.
Both functors take values in $\mathcal B$, and every equivalence of $\PastR[+]{n}$ is inert (\lk{theorem.19.7.2}{Theorem\nobreakspace 19.7.2\null }), so this equivalence lies in $\Fun(N(\mathcal Q),\mathcal B)$.
\end{proof}

\begin{definition}[Staircase presentations]
\label{def:exit-staircase-presentation}
Let $n\geq1$ and $k\geq0$.
A \emph{staircase presentation of length $k$} is a triple $(Y,U_\bullet,\Phi)$ consisting of $Y\in\Past^+(\FlagR{n})$, nested open subsets $U_0\subseteq U_1\subseteq\cdots\subseteq U_k\subseteq\R^n$, and a PL flag isomorphism over $\DSt{k}$ (\lk{definition.13.2.3}{Definition\nobreakspace 13.2.3\null }),
\[
  \Phi\colon\R^n\times\DSt{k}\xrightarrow{\;\cong\;}\Omega_U:=\bigcup_{r=0}^k U_r\times\Row_r^k,
\]
such that $\Phi^*(Y;\Omega_U)\in\Esc^{\Inert}_{k,0}$ (\lk{construction.18.1.16}{Construction\nobreakspace 18.1.16\null }, \lk{definition.20.4.1}{Definition\nobreakspace 20.4.1\null }).
For every $Y\in\Esc^{\Inert}_{0,0}$, the triple $(Y,\R^n,\id)$ is a staircase presentation of length~$0$ with $\id^*(Y;\Omega_{\R^n})=Y$.
\end{definition}

\begin{lemma}[Staircase normal form for inert simplices]
\label{lem:exit-staircase-normal-form}
Let $n\geq1$, $k\geq1$, and $E\in\Esc^{\Inert}_{k,0}$ (\lk{definition.20.4.1}{Definition\nobreakspace 20.4.1\null }).
Then there exist a staircase presentation $(Y,U_\bullet,\Phi)$ of length~$k$ (\lk{definition.20.4.18}{Definition\nobreakspace 20.4.18\null }) with $Y\in\Past(\FlagR{n})$ and strictly nested boxes
\[
  B_0^-\boxin B_0\boxin\cdots\boxin B_k^-\boxin B_k
\]
collared in $Y$ with $\operatorname{ext}(Y\|_{B_k})=Y$ (\lk{definition.17.1.4}{Definition\nobreakspace 17.1.4\null }, \lk{construction.17.1.12}{Construction\nobreakspace 17.1.12\null }), $U_r=\operatorname{int}(B_r)$ for every $0\leq r\leq k$, such that, setting $\widetilde E=\Phi^*(Y;\Omega_U)$:
\begin{enumerate}[label=\textup{(\roman*)}]
  \item\ilb{item:exit-staircase-normal-form-component}
    $\widetilde E$ and $E$ lie in the same path component of $\Esc^{\Inert}_{k,\bullet}$;
  \item\ilb{item:exit-staircase-normal-form-identity}
    for every $0\leq r\leq k$, $\Phi(x,T)=(x,T)$ on $B_r^-\times\Delta^{[r,k]}$;
  \item\ilb{item:exit-staircase-normal-form-core-chain}
    setting $\mathbf B^-=(B_0^-\boxin\cdots\boxin B_k^-)$, one has $(\mathbf B^-,\widetilde E)\in(\CoreCh_k)_0$ (\lk{definition.19.2.1}{Definition\nobreakspace 19.2.1\null }).
\end{enumerate}
\end{lemma}
\begin{proof}[prf:exit-staircase-normal-form]
The Escape Comparison equivalence $\Psi$ identifies $\abs{\Esc^{\Inert}_{k,\bullet}}$ with $\abs{\sNest_{0,k}}$ (\lk{lemma.20.4.5}{Lemma\nobreakspace 20.4.5\null }, \lk{theorem.19.6.1}{Theorem\nobreakspace 19.6.1\null }, \lk{definition.17.3.21}{Definition\nobreakspace 17.3.21\null }, \lk{theorem.17.3.20}{Theorem\nobreakspace 17.3.20\null }).
Choose a vertex $(\mathbf B,A)\in(\sNest_{0,k})_0$ whose image lies in the component of $\Psi_k(E)$.

Set $\mathcal Q=[k]$ and let $\tau$ be the strict box chain obtained by restriction of $(\mathbf B,A)$ to every nondegenerate face.
Use \lk{construction.20.4.9}{Construction\nobreakspace 20.4.9\null } for $\tau$.
For $\gamma=(0<\cdots<k)$, let $\Phi=\Phi_\gamma$ and $Y=Y_k$.
Then $\Phi$ is a PL flag isomorphism onto $\bigcup_r\operatorname{int}(B_r)\times\Row_r^k$ by \lk{lemma.20.4.10}{Lemma\nobreakspace 20.4.10\null }.
Its pullback $\widetilde E=D^{\mathrm{st}}(\gamma)$ is inert by \lk{section*.2460}{Lemma\nobreakspace 20.4.12\null \nobreakspace\textup{{\textup  {(i)}}\null }}.
By \lk{proposition.20.4.17}{Proposition\nobreakspace 20.4.17\null }, the induced escape diagram presents the box-chain functor $D_\tau$.
Thus $\Psi_k(\widetilde E)$ lies in the component of the chosen vertex, which proves the path-component assertion.

For $t\in\Delta^{[r,k]}$, every index $c$ in the support of $t$ satisfies $c\geq r$.
The displacements of these indices vanish on $B_r^-$, since $B_r^-\subseteq N_c$ by the choice of collar width (\lk{section*.2454}{Construction\nobreakspace 20.4.9\null \nobreakspace\textup{{\textup  {(2)}}\null }}, \lk{lemma.20.4.8}{Lemma\nobreakspace 20.4.8\null }).
The formula for $S_\gamma$ in \lk{section*.2456}{Construction\nobreakspace 20.4.9\null \nobreakspace\textup{{\textup  {(4)}}\null }} therefore restricts to the identity on $B_r^-\times\Delta^{[r,k]}$.
Its inverse $\Phi$ restricts to the identity there.

The core-chain lift on $\gamma$ is $(\mathbf B^-,\widetilde E)$ by \lk{lemma.20.4.13}{Lemma\nobreakspace 20.4.13\null }.
The assertions on the boxes and on $\operatorname{ext}(Y\|_{B_k})$ follow from \lk{lemma.20.4.8}{Lemma\nobreakspace 20.4.8\null } and \lk{section*.2068}{Lemma\nobreakspace 17.1.13\null \nobreakspace\textup{{\textup  {(i)}}\null }}.
\end{proof}

The fibres of $\pi$ over staircase presentations are computed by Lurie's relative nerve of $r\mapsto\Exit(U_r,Y)$ (\lk{lemma.20.4.22}{Lemma\nobreakspace 20.4.22\null }).

\begin{construction}[The relative exit nerve of a nested system]
\label{con:exit-model-cocart}
Let $n\geq0$, let $\mathcal Q$ be a small poset, and let $X_\bullet$ be a nested system over $\mathcal Q$ (\lk{definition.20.4.6}{Definition\nobreakspace 20.4.6\null }).
For every $q\in\mathcal Q$, let $\Exit(X_q)=\Sing^{[n]}(X_q)$ be the exit category with respect to $d_q$ (\lk{definition.20.3.1}{Definition\nobreakspace 20.3.1\null }).
For every $m\geq0$, define $\Exit_{\mathcal Q}(X_\bullet)_m$ to be the set of pairs $(\alpha,\sigma)$ with $\alpha=(q_0\leq\cdots\leq q_m)\in N(\mathcal Q)_m$ and $\sigma\in\Exit(X_{q_m})_m$ satisfying, for every $0\leq j\leq m$ (\lk{definition.11.4.4}{Definition\nobreakspace 11.4.4\null }),
\[
  \sigma(\Row_j^m)\subseteq X_{q_j}.
\]
For all $m,m'\geq0$ and every monotone map $\beta\colon[m']\to[m]$, put $\beta^*(\alpha,\sigma)=(\alpha\circ\beta,\sigma\circ\abs{\beta})$.
Write $p_X\colon\Exit_{\mathcal Q}(X_\bullet)\to N(\mathcal Q)$ for the first projection, and write $d_{\Exit}\colon\Exit_{\mathcal Q}(X_\bullet)\to N([n])$ for the map sending $(\alpha,\sigma)\in\Exit_{\mathcal Q}(X_\bullet)_m$ to the \emph{dimension tuple} $(a_0\leq\cdots\leq a_m)\in N([n])_m$ of $\sigma$, whose entries are the labels $a_j=d_{q_m}(\sigma(e_j))$ of its vertices.

For a monotone family $K=(K_q)_{q\in\mathcal Q}$ of conically $[n]$-stratified subspaces of a single conically $[n]$-stratified space $(X,d_X)$ (\lk{definition.20.4.6}{Definition\nobreakspace 20.4.6\null }), write $\Exit_{\mathcal Q}(K,X)$ for $\Exit_{\mathcal Q}(X_\bullet)$ and $p_K\colon\Exit_{\mathcal Q}(K,X)\to N(\mathcal Q)$ for $p_X$.
When $k\geq0$, $\mathcal Q=[k]$, $(X,d_X)=(\R^n,d_Y)$ for $Y\in\Past^+(\FlagR{n})$, and $K_r=U_r$ ($0\leq r\leq k$) are open subsets with $U_0\subseteq\cdots\subseteq U_k$, write $\Exit_{[k]}(U_\bullet,Y)$ for $\Exit_{[k]}(K,X)$ and $p_U\colon\Exit_{[k]}(U_\bullet,Y)\to\Delta^k$ for $p_K$.
\end{construction}

\begin{lemma}[The relative exit nerve is a cocartesian fibration]
\label{lem:exit-model-cocart-properties}
Keep the notation of \lk{construction.20.4.20}{Construction\nobreakspace 20.4.20\null }.
\begin{enumerate}[label=\textup{(\roman*)}]
  \item\ilb{item:exit-model-cocart-relative-nerve}
    For all $q\leq q'$ in $\mathcal Q$, $\Exit(X_q)$ is a simplicial subset of $\Exit(X_{q'})$.
    The operators $\beta^*$ make $\Exit_{\mathcal Q}(X_\bullet)$ a simplicial set strictly isomorphic over $N(\mathcal Q)$ to Lurie's relative nerve $N_F(\mathcal Q)$ (\cite[{Definition~3.2.5.2}]{Lur09}) of the functor $F\colon\mathcal Q\to\sSet$ sending $q\mapsto\Exit(X_q)$ with inclusion transitions, and make $d_{\Exit}\colon\Exit_{\mathcal Q}(X_\bullet)\to N([n])$ a map of simplicial sets.
    For a single ambient space $(X,d_X)$ and monotone family $K=(K_q)_{q\in\mathcal Q}$, $\Exit_{\mathcal Q}(K,X)$ coincides with the simplicial subset of $N(\mathcal Q)\times\Sing^{[n]}(X)$ consisting of pairs $(\alpha,\sigma)$ with $\sigma(\Row_j^m)\subseteq K_{q_j}$ for every $0\leq j\leq m$.
  \item\ilb{item:exit-model-cocart-fibration}
    The projection $p_X\colon\Exit_{\mathcal Q}(X_\bullet)\to N(\mathcal Q)$ is a cocartesian fibration of $\infty$-categories with fibre $p_X^{-1}(q)=\Exit(X_q)$ over every $q\in\mathcal Q$.
    An edge $((q_0\leq q_1),\gamma)$ of $\Exit_{\mathcal Q}(X_\bullet)$ is $p_X$-cocartesian if and only if $d_{q_1}\circ\gamma$ is constant on $\abs{\Delta^1}$.
    The cocartesian fibration $p_X$ straightens to the diagram $q\mapsto\Exit(X_q)$, with transition functors induced by the inclusions, in $\Fun(N(\mathcal Q),\CatInf)$.
\end{enumerate}
\end{lemma}
\begin{proof}[prf:exit-model-cocart-properties]
\emph{Assertion~\lk{section*.2472}{\textup{{\textup  {(i)}}\null }}.}
Let $q\leq q'$ in $\mathcal Q$.
Because $X_q$ is a subspace of $X_{q'}$ with $d_{q'}|_{X_q}=d_q$, a continuous map $\abs{\Delta^m}\to X_q$ belongs to $\Exit(X_q)_m$ if and only if its composite with $X_q\hookrightarrow X_{q'}$ belongs to $\Exit(X_{q'})_m$, so $\Exit(X_q)\subseteq\Exit(X_{q'})$ is a simplicial subset.
For every $(\alpha,\sigma)\in\Exit_{\mathcal Q}(X_\bullet)_m$ and every monotone map $\beta\colon[m']\to[m]$, the inclusion $\abs{\beta}(\Row_i^{m'})\subseteq\Row_{\beta(i)}^m$ (\lk{lemma.11.4.9}{Lemma\nobreakspace 11.4.9\null }) gives $(\sigma\circ\abs{\beta})(\Row_i^{m'})\subseteq X_{q_{\beta(i)}}\subseteq X_{q_{\beta(m')}}$ for every $0\leq i\leq m'$.
Since $\abs{\Delta^{m'}}=\bigcup_{i=0}^{m'}\Row_i^{m'}$, $\sigma\circ\abs{\beta}$ takes values in $X_{q_{\beta(m')}}$ and is an exit simplex of $X_{q_m}$, hence of $X_{q_{\beta(m')}}$, with dimension tuple $\beta^*d_{\Exit}(\alpha,\sigma)$.
These operators compose strictly, making $\Exit_{\mathcal Q}(X_\bullet)$ a simplicial set and $d_{\Exit}\colon\Exit_{\mathcal Q}(X_\bullet)\to N([n])$ a map of simplicial sets.

Because every $F(q\leq q')$ is injective, a map $\Delta^m\to N_F(\mathcal Q)$ (\cite[{Definition~3.2.5.2}]{Lur09}) over $\alpha=(q_0\leq\cdots\leq q_m)$ is uniquely determined by $\sigma\in\Exit(X_{q_m})_m$ subject to $\sigma(\abs{\Delta^{J'}})\subseteq X_{q_{\max J'}}$ for every nonempty $J'\subseteq[m]$.
Since $\abs{\Delta^{J'}}\subseteq\bigcup_{r=0}^{\max J'}\Row_r^m$ and $X_{q_r}\subseteq X_{q_{\max J'}}$ for $r\leq\max J'$, the row condition implies this condition; conversely, taking $J'=\{0,\ldots,j\}$ and using $\Row_j^m\subseteq\abs{\Delta^{\{0,\ldots,j\}}}$ recovers the row condition.
Both sides have the same simplicial operators, giving the strict isomorphism $N_F(\mathcal Q)\xrightarrow{\cong}\Exit_{\mathcal Q}(X_\bullet)$ over $N(\mathcal Q)$.
For a single ambient space $(X,d_X)$ and monotone family $K=(K_q)_{q\in\mathcal Q}$, every $(\alpha,\sigma)\in N(\mathcal Q)_m\times\Sing^{[n]}(X)_m$ satisfying $\sigma(\Row_j^m)\subseteq K_{q_j}$ ($0\leq j\leq m$) satisfies $\sigma(\abs{\Delta^m})=\bigcup_{j=0}^m\sigma(\Row_j^m)\subseteq K_{q_m}$, hence $\sigma\in\Exit(K_{q_m},d_X)_m$, identifying $\Exit_{\mathcal Q}(K,X)$ with the stated simplicial subset of $N(\mathcal Q)\times\Sing^{[n]}(X)$.

\emph{Assertion~\lk{section*.2473}{\textup{{\textup  {(ii)}}\null }}.}
For every $q\in\mathcal Q$, $F(q)=\Exit(X_q)$ is an $\infty$-category whose equivalences are the single-stratum edges, that is, the edges $\gamma$ with $d_q\circ\gamma$ constant on $\abs{\Delta^1}$ (\lk{theorem.A.12.1}{Theorem\nobreakspace A.12.1\null }).
By~\lk{section*.2472}{\textup{{\textup  {(i)}}\null }}, $p_X\colon\Exit_{\mathcal Q}(X_\bullet)\to N(\mathcal Q)$ is strictly isomorphic over $N(\mathcal Q)$ to $N_F(\mathcal Q)\to N(\mathcal Q)$, with fibre $p_X^{-1}(q)=\Exit(X_q)$ over every $q\in\mathcal Q$.
Since $N(\mathcal Q)$ is an $\infty$-category, \cite[{Corollary~5.3.3.16, \href{https://kerodon.net/tag/046Y}{Tag\nobreakspace 046Y}}]{Lur18} and \cite[{Example~5.6.5.6, \href{https://kerodon.net/tag/0385}{Tag\nobreakspace 0385}}]{Lur18} show that $p_X$ is a cocartesian fibration of $\infty$-categories, that an edge $((q_0\leq q_1),\gamma)$ is $p_X$-cocartesian if and only if $\gamma$ is an equivalence in $\Exit(X_{q_1})$ (equivalently $d_{q_1}\circ\gamma$ is constant on $\abs{\Delta^1}$, equivalently its image under $d_{\Exit}$ is a degenerate edge of $N([n])$), and that $p_X$ straightens to $q\mapsto\Exit(X_q)$ with inclusion transitions in $\Fun(N(\mathcal Q),\CatInf)$.
\end{proof}

\begin{lemma}[Fibres of exit sections are functor groupoids into the relative exit nerve]
\label{lem:exit-model-cocart-shuffle}
Let $n\geq1$, let $k\geq0$, let $(Y,U_\bullet,\Phi)$ be a staircase presentation of length~$k$ (\lk{definition.20.4.18}{Definition\nobreakspace 20.4.18\null }), and put $\widetilde E=\Phi^*(Y;\Omega_U)$.
For $m\geq0$ and a monotone map $\theta\colon[m]\to[k]$, set $\Phi_\theta(z,t)=\pr_{\R^n}\Phi(z,\abs{\theta}(t))$.
Then postcomposition with $\Phi_\theta$ is a strict isomorphism of simplicial sets
\[
  (\Phi_\theta)_*\colon\pi_m^{-1}(\theta^*\widetilde E)
  \xrightarrow{\;\cong\;}
  \Fun_{/\Delta^k}\bigl(\Delta^m,\,\Exit_{[k]}(U_\bullet,Y)\bigr)^{\simeq}
\]
(\lk{construction.20.4.2}{Construction\nobreakspace 20.4.2\null }, \lk{construction.20.4.20}{Construction\nobreakspace 20.4.20\null }).
It is natural in $([m],\theta)\in(\Delta_{/[k]})^{\op}$ and satisfies $d_{\Exit}\circ(\Phi_\theta)_*=\dim_{\mathrm{rel}}$.
Here $d_{\Exit}$ also denotes postcomposition with the dimension map, with values in the discrete simplicial set $\Fun(\Delta^m,N([n]))^{\simeq}=N([n])_m$.
\end{lemma}
\begin{proof}[prf:exit-model-cocart-shuffle]
For every $0\leq r\leq k$, $(U_r,Y)\in\PLStrat$ (\lk{lemma.11.2.36}{Lemma\nobreakspace 11.2.36\null }) is conically $[n]$-stratified (\lk{lemma.20.3.4}{Lemma\nobreakspace 20.3.4\null }).
Fix $m\geq0$ and a monotone map $\theta\colon[m]\to[k]$, and set $\Omega_\theta=\bigcup_{j=0}^m U_{\theta(j)}\times\Row_j^m$.

\emph{Step~1: $(\Phi_\theta)_*$ is a bijection onto the maps satisfying~\lk{equation.20.2}{Equation\nobreakspace 20.2\null }.}
Because $(y,t)\in\Omega_\theta$ implies $(y,\abs{\theta}(t))\in\Omega_U$ (\lk{lemma.11.4.9}{Lemma\nobreakspace 11.4.9\null }), the map $(z,t)\mapsto(\Phi_\theta(z,t),t)$ is a PL flag isomorphism $\R^n\times\DSt{m}\xrightarrow{\cong}\Omega_\theta$ over $\DSt{m}$ with continuous inverse $(y,t)\mapsto(\pr_{\R^n}\Phi^{-1}(y,\abs{\theta}(t)),t)$.
Hence $d_{\theta^*\widetilde E}(z,t)=d_Y(\Phi_\theta(z,t))$ for every $(z,t)\in\R^n\times\abs{\Delta^m}$ (\lk{section*.1381}{Lemma\nobreakspace 13.3.3\null \nobreakspace\textup{{\textup  {(i)}}\null }}, \lk{lemma.18.1.17}{Lemma\nobreakspace 18.1.17\null }).
Thus, for every $p\geq0$, postcomposition with $\Phi_\theta$ sends $((\theta^*\widetilde E)\times\Delta^p,x)\in\pi_m^{-1}(\theta^*\widetilde E)_p$ to $y(t,u)=\Phi_\theta(x(t,u),t)$ and defines a bijection onto the set of continuous maps $y\colon\abs{\Delta^m}\times\abs{\Delta^p}\to\R^n$ for which there exists $a=(a_0\leq\cdots\leq a_m)\in N([n])_m$ satisfying, for every $0\leq j\leq m$ and every $(t,u)\in\Row_j^m\times\abs{\Delta^p}$,
\begin{equation}\label{eq:exit-row-exit}
  y\bigl(\Row_j^m\times\abs{\Delta^p}\bigr)\subseteq U_{\theta(j)}
  \quad\text{and}\quad
  d_Y\bigl(y(t,u)\bigr)=a_j.
\end{equation}

\emph{Step~2: an edge of the fibre over $\theta$ is an equivalence if and only if its evaluation at every vertex has constant dimension.}
The projection $p_U\colon\Exit_{[k]}(U_\bullet,Y)\to\Delta^k$ is a categorical fibration (\lk{section*.2472}{Lemma\nobreakspace 20.4.21\null \nobreakspace\textup{{\textup  {(i)}}\null }}, \cite[{Corollary~5.3.3.16, \href{https://kerodon.net/tag/046Y}{Tag\nobreakspace 046Y}}]{Lur18}, \cite[{Corollary~5.6.7.5, \href{https://kerodon.net/tag/029G}{Tag\nobreakspace 029G}}]{Lur18}, \cite[{Proposition~4.5.6.1, \href{https://kerodon.net/tag/01FR}{Tag\nobreakspace 01FR}}]{Lur18}), and $\Fun(\Delta^m,\Delta^k)$ is the nerve of a poset, whose only equivalences are identities.
Therefore a morphism in the fibre $\Fun_{/\Delta^k}(\Delta^m,\Exit_{[k]}(U_\bullet,Y))$ over $\theta$ is an equivalence there if and only if it is an equivalence in $\Fun(\Delta^m,\Exit_{[k]}(U_\bullet,Y))$.
By \lk{proposition.A.1.6}{Proposition\nobreakspace A.1.6\null }, this holds if and only if its evaluation at every vertex $j\in[m]$ is an equivalence in $\Exit_{[k]}(U_\bullet,Y)_{\theta(j)}=\Exit(U_{\theta(j)},Y)$, that is, has constant dimension in $U_{\theta(j)}$ (\lk{theorem.A.12.1}{Theorem\nobreakspace A.12.1\null }).

\emph{Step~3: maps satisfying~\lk{equation.20.2}{Equation\nobreakspace 20.2\null } are exactly the $p$-simplices of the maximal subgroupoid.}
Denote the vertices of $\Delta^m$ by $e_0,\ldots,e_m$ and the vertices of $\Delta^p$ by $v_0,\ldots,v_p$.
Under the adjunction $\abs{\cdot}\dashv\Sing$, a continuous map $y\colon\abs{\Delta^m}\times\abs{\Delta^p}\to\R^n$ corresponds to a simplicial map $\widehat y\colon\Delta^m\times\Delta^p\to\Sing(\R^n)$.
For every $\ell\geq0$, every $\ell$-simplex $(\alpha,\beta)\colon[\ell]\to[m]\times[p]$ of $\Delta^m\times\Delta^p$, every $0\leq r\leq\ell$, and every $\lambda\in\Row_r^\ell$, putting $(t,u)=(\abs{\alpha}(\lambda),\abs{\beta}(\lambda))$, \lk{lemma.11.4.9}{Lemma\nobreakspace 11.4.9\null } gives $\max(t)=\alpha(r)$, so $(t,u)\in\Row_{\alpha(r)}^m\times\abs{\Delta^p}$.
If $y$ satisfies \lk{equation.20.2}{Equation\nobreakspace 20.2\null }, then on $\Row_r^\ell$ we have $y(t,u)\in U_{\theta(\alpha(r))}$ and $d_Y(y(t,u))=a_{\alpha(r)}$ with $a_{\alpha(0)}\leq\cdots\leq a_{\alpha(\ell)}$.
Hence $(\theta\circ\pr_1,\widehat y)$ defines a $p$-simplex of $\Fun_{/\Delta^k}(\Delta^m,\Exit_{[k]}(U_\bullet,Y))$ whose restriction to $\{j\}\times\Delta^{\{s,s'\}}$ ($0\leq s<s'\leq p$) has constant dimension $a_j$, so $(\theta\circ\pr_1,\widehat y)\in\Fun_{/\Delta^k}(\Delta^m,\Exit_{[k]}(U_\bullet,Y))^{\simeq}_p$ by Step~2.

Conversely, let $(\theta\circ\pr_1,\widehat y)\in\Fun_{/\Delta^k}(\Delta^m,\Exit_{[k]}(U_\bullet,Y))^{\simeq}_p$, and set $a_j=d_Y(y(e_j,v_0))$ for every $0\leq j\leq m$; restricting to $\Delta^m\times\{v_0\}$ yields $a_0\leq\cdots\leq a_m$.
Given $0\leq j\leq m$ and $(t,u)\in\Row_j^m\times\abs{\Delta^p}$, choose a shuffle $(m+p)$-simplex $(\alpha,\beta)$ of $\Delta^m\times\Delta^p$ whose geometric realization contains $(t,u)=(\abs{\alpha}(\lambda),\abs{\beta}(\lambda))$ for some $0\leq r\leq m+p$ and some $\lambda\in\Row_r^{m+p}$.
Then $\alpha(r)=j$, so $y(t,u)\in U_{\theta(\alpha(r))}=U_{\theta(j)}$ and $d_Y(y(t,u))=d_Y(y(e_j,v_{\beta(r)}))$.
The possibly degenerate edge of $\{j\}\times\Delta^p$ from $v_0$ to $v_{\beta(r)}$ maps to an equivalence in $\Exit(U_{\theta(j)},Y)$, so Step~2 gives $d_Y(y(e_j,v_{\beta(r)}))=d_Y(y(e_j,v_0))=a_j$.
Thus \lk{equation.20.2}{Equation\nobreakspace 20.2\null } holds.

\emph{Step~4: naturality and dimension compatibility.}
For every morphism $\beta\colon([m'],\theta\beta)\to([m],\theta)$ in $\Delta_{/[k]}$, we have $\Phi_{\theta\beta}(z,t)=\Phi_\theta(z,\abs{\beta}(t))$ for all $(z,t)\in\R^n\times\abs{\Delta^{m'}}$, so $(\Phi_\theta)_*$ is natural in $([m],\theta)\in(\Delta_{/[k]})^{\op}$ (and is a strict isomorphism of simplicial sets in the external degree $p$).
Finally, $d_Y(\Phi_\theta(x(t,u),t))=d_{\theta^*\widetilde E}(x(t,u),t)$ by Step~1.
Evaluating at $(e_j,v_0)$ for $0\leq j\leq m$, we obtain $d_{\Exit}\circ(\Phi_\theta)_*=\dim_{\mathrm{rel}}$.
\end{proof}

\begin{lemma}[Exit sections over a simplex are the relative exit nerve]
\label{lem:exit-exit-section-pullback}
Let $n\geq1$ and $k\geq0$, let $E\in\Esc^{\Inert}_{k,0}$ represent $\sigma_E\colon G_\infty(\Delta^k)\to\mathcal B_\bullet$, and let $(Y,U_\bullet,\Phi)$ be a staircase presentation of length~$k$ (\lk{definition.20.4.18}{Definition\nobreakspace 20.4.18\null }) whose pullback $\widetilde E=\Phi^*(Y;\Omega_U)$ lies in the same path component of $\Esc^{\Inert}_{k,\bullet}$ as $E$ (existing by \lk{lemma.20.4.19}{Lemma\nobreakspace 20.4.19\null } for $k\geq1$, and $(E,\R^n,\id)$ for $k=0$).
Then $(\abs{\pi},\dim_{\mathrm{rel}})$ and $(p_U,d_{\Exit})$ (\lk{construction.20.4.2}{Construction\nobreakspace 20.4.2\null }, \lk{construction.20.4.20}{Construction\nobreakspace 20.4.20\null }) induce an equivalence in $\Fun(\Delta^{\op},\Spa)_{/G_\infty(\Delta^k)\times N([n])}$:
\[
  \ExSec_\bullet\mathop{\times}_{\mathcal B_\bullet}G_\infty(\Delta^k)
  \;\simeq\;
  G_\infty\bigl(\Exit_{[k]}(U_\bullet,Y)\bigr).
\]
\end{lemma}
\begin{proof}[prf:exit-exit-section-pullback]
Choose a $1$-simplex $H\in\Esc^{\Inert}_{k,1}$ from $\widetilde E$ to $E$ in the Kan complex $\Esc^{\Inert}_{k,\bullet}$ (\lk{section*.2443}{Lemma\nobreakspace 20.4.4\null \nobreakspace\textup{{\textup  {(ii)}}\null }}).
For all $m,p\geq0$, sending $(\theta,\sigma)\in\Hom_\Delta([m],[k])\times\Hom_\Delta([p],[1])$ to $(\theta,\sigma)^*H$ defines a strict bisimplicial map $\Delta^k\times\Delta^1\to\Esc^{\Inert}_{\bullet,\bullet}$ (with $\Delta^k$ in the internal degree $m$ and $\Delta^1$ in the external degree $p$) restricting to $\widetilde E$ at~$0$ and to $E$ at~$1$.
For every $m\geq0$ and every $\theta\colon[m]\to[k]$, let $\pi_{H,\theta}\colon P_{H,\theta}\to\Delta^1$ be the strict pullback of the Kan fibration $\pi_m\colon\ExSec_{m,\bullet}\to\Esc^{\Inert}_{m,\bullet}$ (\lk{section*.2443}{Lemma\nobreakspace 20.4.4\null \nobreakspace\textup{{\textup  {(ii)}}\null }}) along $\theta^*H\colon\Delta^1\to\Esc^{\Inert}_{m,\bullet}$.
Because the endpoint inclusions $\{0\}\hookrightarrow\Delta^1$ and $\{1\}\hookrightarrow\Delta^1$ are weak equivalences and $\pi_{H,\theta}$ is a Kan fibration, right properness of the Kan--Quillen model structure (\lk{proposition.A.9.11}{Proposition\nobreakspace A.9.11\null }) gives a zigzag of weak equivalences of simplicial sets,
\[
  \pi_m^{-1}(\theta^*\widetilde E)
  \xrightarrow{\;\simeq\;}
  P_{H,\theta}
  \xleftarrow{\;\simeq\;}
  \pi_m^{-1}(\theta^*E),
\]
natural in $([m],\theta)\in(\Delta_{/[k]})^{\op}$ and strictly commuting with $\dim_{\mathrm{rel}}$.

Because $G_\infty(\Delta^k)_m=\Hom_\Delta([m],[k])$ is discrete and strict pullbacks along the Kan fibration $\pi_m$ compute pullbacks in $\Spa$ (\lk{section*.2443}{Lemma\nobreakspace 20.4.4\null \nobreakspace\textup{{\textup  {(ii)}}\null }}, \lk{proposition.13.1.1}{Proposition\nobreakspace 13.1.1\null }), \lk{lemma.20.4.22}{Lemma\nobreakspace 20.4.22\null } yields natural equivalences in $\Fun(\Delta^{\op},\Spa)_{/G_\infty(\Delta^k)\times N([n])}$,
\begin{equations*}[rL]
  \bigl(\ExSec_\bullet\times_{\mathcal B_\bullet}G_\infty(\Delta^k)\bigr)_m
  &\;\simeq\;\coprod_{\theta\colon[m]\to[k]}\abs[\big]{\pi_m^{-1}(\theta^*E)}
  \;\simeq\;\coprod_{\theta\colon[m]\to[k]}\abs[\big]{\pi_m^{-1}(\theta^*\widetilde E)}\\
  &\;\cong\;\coprod_{\theta\colon[m]\to[k]}\abs[\big]{\Fun_{/\Delta^k}\bigl(\Delta^m,\Exit_{[k]}(U_\bullet,Y)\bigr)^{\simeq}}
  \;=\;G_\infty\bigl(\Exit_{[k]}(U_\bullet,Y)\bigr)_m.
\end{equations*}
Here the final equality holds because $\Fun(\Delta^m,\Delta^k)$ is the nerve of a poset, so $\Fun(\Delta^m,\Exit_{[k]}(U_\bullet,Y))^{\simeq}$ decomposes strictly as the coproduct of its fibres over $\theta\in\Hom_\Delta([m],[k])$.
\end{proof}

\needspace{4\baselineskip}
\begin{corollary}[The Segal nerve preserves limits and reflects colimits]
\label{cor:emod-segal-nerve-limits}
The Segal nerve functor $G_\infty\colon\CatInf\hookrightarrow\Fun(\Delta^{\op},\Spa)$ given by the $n=1$ case of \lk{theorem.A.3.6}{Theorem\nobreakspace A.3.6\null } preserves all small limits and reflects all small colimits: every cocone in $\CatInf$ whose image under $G_\infty$ is a colimit in $\Fun(\Delta^{\op},\Spa)$ is a colimit in $\CatInf$.
\end{corollary}
\begin{proof}[prf:emod-segal-nerve-limits]
For every $m\geq0$, the functor $G_\infty(-)_m=\Fun(\Delta^m,-)^{\simeq}\simeq\Map_{\CatInf}(\Delta^m,-)$ is corepresentable and therefore preserves all small limits; since limits in $\Fun(\Delta^{\op},\Spa)$ are computed levelwise, $G_\infty$ preserves all small limits.
Because $G_\infty$ is fully faithful (\lk{theorem.A.3.6}{Theorem\nobreakspace A.3.6\null }), it reflects all small colimits by comparing mapping spaces into every $\cD\in\CatInf$.
\end{proof}

\begin{theorem}[Exit sections form a cocartesian fibration]
\label{thm:exit-cocart-exit}
Let $n\geq0$, and keep the notation of \lk{definition.20.4.1}{Definition\nobreakspace 20.4.1\null } and \lk{construction.20.4.2}{Construction\nobreakspace 20.4.2\null }, with $\mathcal B_\bullet=(\PastR[+]{n})^{\Inert}$ (\lk{lemma.20.4.5}{Lemma\nobreakspace 20.4.5\null }).
\begin{enumerate}[label=\textup{(\roman*)}]
  \item\ilb{item:exit-cocart-exit-css}
    The simplicial space $\ExSec_\bullet$ is a complete Segal space.
  \item\ilb{item:exit-cocart-exit-cocart}
    Under \lk{theorem.A.3.6}{Theorem\nobreakspace A.3.6\null }, $\abs{\pi}\colon\ExSec_\bullet\to\mathcal B_\bullet$ corresponds to a small cocartesian fibration $p\colon\ExSec\to\mathcal B$ of $\infty$-categories whose $p$-cocartesian edges are the edges whose image under $\dim_{\mathrm{rel}}\colon\ExSec\to N([n])$ is degenerate (constant fibre dimension).
\end{enumerate}
\end{theorem}
\begin{proof}[prf:exit-cocart-exit]
For $n=0$, $\abs{\pi}\colon\Delta^0\xrightarrow{\cong}\Delta^0$ is the identity and both assertions hold; assume $n\geq1$.

\emph{Assertion~\lk{section*.2478}{\textup{{\textup  {(i)}}\null }}.}

\emph{Step~1: $\ExSec_\bullet$ is a Segal space.}
Fix $k\geq2$ and consider the commutative square of spine maps
\[
  \dg{187}{232.71216pt}{26.51251pt}{25.68039pt}
\]
The bottom arrow is an equivalence because $\mathcal B_\bullet$ is a complete Segal space (\lk{theorem.19.7.2}{Theorem\nobreakspace 19.7.2\null }).
Because fibres commute with pullbacks in $\Spa$, for every vertex $E\in\Esc^{\Inert}_{k,0}$ the induced map on fibres over $E$ and $\mathrm{sp}(E)$ identifies under \lk{lemma.20.4.23}{Lemma\nobreakspace 20.4.23\null } with the fibre over $\id_{[k]}$ of the spine map of $G_\infty(\Exit_{[k]}(U_\bullet,Y))$, which is an equivalence because $\Exit_{[k]}(U_\bullet,Y)$ is an $\infty$-category (\lk{section*.2473}{Lemma\nobreakspace 20.4.21\null \nobreakspace\textup{{\textup  {(ii)}}\null }}, \lk{theorem.A.3.6}{Theorem\nobreakspace A.3.6\null }).
Hence $\ExSec_\bullet$ is a Segal space.

\emph{Step~2: $\ExSec_\bullet$ is complete.}
Consider the commutative square of degeneracy maps into the subspaces of homotopy equivalences:
\[
  \dg{188}{119.081pt}{26.8054pt}{26.8054pt}
\]
The bottom arrow is an equivalence because $\mathcal B_\bullet$ is complete.
Fix $Y\in\Esc^{\Inert}_{0,0}$.
\begin{enumerate}[label=\textup{(\arabic*)}]
  \item Every homotopy equivalence $f\in\ExSec_1^{\mathrm{eq}}$ maps under the morphism of Segal spaces $\dim_{\mathrm{rel}}\colon\ExSec_\bullet\to N([n])$ to an invertible edge in the poset $N([n])$, so $\dim_{\mathrm{rel}}(f)=(a_0\leq a_1)$ satisfies $a_0=a_1$.
  \item Applying \lk{lemma.20.4.22}{Lemma\nobreakspace 20.4.22\null } to the length-$0$ staircase presentation $(Y,\R^n,\id)$ (\lk{definition.20.4.18}{Definition\nobreakspace 20.4.18\null }) with $\theta=s_0\colon[1]\to[0]$ identifies
  \[
    \fib_{s_0(Y)}(\ExSec_1\to\mathcal B_1)
    \;\simeq\;
    \abs[\big]{\Fun\bigl(\Delta^1,\Exit(\R^n,Y)\bigr)^{\simeq}}.
  \]
  In this fibre, the components with degenerate image under $d_{\Exit}$ are the single-stratum edges, which are the equivalences of $\Exit(\R^n,Y)$ (\lk{theorem.A.12.1}{Theorem\nobreakspace A.12.1\null }).
  Conversely, every equivalence in the fibre $\Exit(\R^n,Y)$ maps into $\ExSec_1^{\mathrm{eq}}$ along the fibre inclusion $G_\infty(\Exit(\R^n,Y))\simeq\ExSec_\bullet\times_{\mathcal B_\bullet}\{Y\}\to\ExSec_\bullet$.
  \item Combining~\textup{(1)} and~\textup{(2)} yields the fibre identifications
  \begin{equations*}[rL]
    \fib_Y(\ExSec_0\to\mathcal B_0)
    &\;\simeq\;G_\infty\bigl(\Exit(\R^n,Y)\bigr)_0,\\
    \fib_{s_0(Y)}(\ExSec_1^{\mathrm{eq}}\to\mathcal B_1^{\mathrm{eq}})
    &\;\simeq\;G_\infty\bigl(\Exit(\R^n,Y)\bigr)_1^{\mathrm{eq}}.
  \end{equations*}
  Under these identifications, the induced map on fibres is the degeneracy $s_0$ of the complete Segal space $G_\infty(\Exit(\R^n,Y))$, hence an equivalence (\lk{theorem.A.3.6}{Theorem\nobreakspace A.3.6\null }).
\end{enumerate}
Therefore $s_0\colon\ExSec_0\to\ExSec_1^{\mathrm{eq}}$ is an equivalence, and $\ExSec_\bullet$ is a complete Segal space.

\emph{Assertion~\lk{section*.2479}{\textup{{\textup  {(ii)}}\null }}.}
By \lk{theorem.A.3.6}{Theorem\nobreakspace A.3.6\null }, $\abs{\pi}\colon\ExSec_\bullet\to\mathcal B_\bullet$ corresponds to a functor of $\infty$-categories $p\colon\ExSec\to\mathcal B$, which we represent by an equivalent categorical fibration (in particular an inner fibration).
Because $G_\infty$ preserves small limits (\lk{corollary.20.4.24}{Corollary\nobreakspace 20.4.24\null }), \lk{lemma.20.4.23}{Lemma\nobreakspace 20.4.23\null } at $k=1$ implies that for every edge $e\colon\Delta^1\to\mathcal B$ represented by $E\in\Esc^{\Inert}_{1,0}$, the pullback $\ExSec\times_{\mathcal B}\Delta^1\to\Delta^1$ is equivalent over $\Delta^1\times N([n])$ to the cocartesian fibration $p_U\colon\Exit_{[1]}(U_\bullet,Y)\to\Delta^1$ of \lk{section*.2473}{Lemma\nobreakspace 20.4.21\null \nobreakspace\textup{{\textup  {(ii)}}\null }} (where $U_0\subseteq U_1=\operatorname{int}(B_1)$).
Hence $p$ is a locally cocartesian fibration whose locally $p$-cocartesian edges are the edges with degenerate image under $\dim_{\mathrm{rel}}\colon\ExSec\to N([n])$.
For every $2$-simplex $\sigma$ of $\ExSec$ with $\dim_{\mathrm{rel}}(\sigma)=(a_0\leq a_1\leq a_2)\in N([n])_2$, if $d_2\sigma$ and $d_0\sigma$ are locally $p$-cocartesian ($a_0=a_1$ and $a_1=a_2$), then $a_0=a_2$, so $d_1\sigma$ is locally $p$-cocartesian.
By the dual of \cite[{Corollary~5.1.5.10, \href{https://kerodon.net/tag/01V6}{Tag\nobreakspace 01V6}}]{Lur18}, $p$ is a cocartesian fibration whose $p$-cocartesian edges are the edges with degenerate image under $\dim_{\mathrm{rel}}$.
For every $Y\in\mathcal B$, the fibre $\Exit(\R^n,Y)\subseteq\Sing(\R^n)$ is small, so $p$ is a small cocartesian fibration and admits a straightening (dual of \cite[{Theorem~3.2.0.1}]{Lur09}).
\end{proof}

\section{The exit-path functor}\label{sec:exit-exit-functor}

Straightening the exit-section fibration yields the exit-path functor $\Exit_n\colon(\PastR[+]{n})^{\Inert}\to\CatInf$ (\lk{construction.20.5.1}{Construction\nobreakspace 20.5.1\null }).
Exit presentations compute it on poset-indexed diagrams (\lk{proposition.20.5.3}{Proposition\nobreakspace 20.5.3\null }).
With the collar stretches of \lk{proposition.20.4.17}{Proposition\nobreakspace 20.4.17\null } this identifies $\Exit_n$ on diagrams, zooms, moduli paths, cores, and strict box chains.

\begin{construction}[The exit-path functor]
\label{con:exit-exit-functor}
For $n\geq0$, let $\Exit_n\colon(\PastR[+]{n})^{\Inert}\to\CatInf$ be the straightening of the cocartesian fibration $p\colon\ExSec\to(\PastR[+]{n})^{\Inert}$ of \lk{theorem.20.4.25}{Theorem\nobreakspace 20.4.25\null }, and set $\Exit_n^{\op}=(-)^{\op}\circ\Exit_n$.
\end{construction}

\begin{lemma}[Functors into a categorical fibration strictify over the base]
\label{lem:exit-categorical-fibration-strictification}
Let $p\colon\cE\to\cB$ be a categorical fibration of $\infty$-categories, let $K$ be a simplicial set, and let $F\colon K\to\cE$ and $G\colon K\to\cB$ be maps of simplicial sets equipped with a natural equivalence $\eta\colon p\circ F\xrightarrow{\simeq}G$ in $\Fun(K,\cB)$.
Then there exist a map $F'\colon K\to\cE$ satisfying $p\circ F'=G$ strictly and a natural equivalence $\widetilde\eta\colon F\xrightarrow{\simeq}F'$ in $\Fun(K,\cE)$ satisfying $p\circ\widetilde\eta=\eta$.
\end{lemma}
\begin{proof}[prf:exit-categorical-fibration-strictification]
By \cite[{Remark~4.5.4.7, \href{https://kerodon.net/tag/01EE}{Tag\nobreakspace 01EE}}]{Lur18}, crossing with $K$ preserves cofibrations that are categorical equivalences, so by adjunction $\Fun(K,p)\colon\Fun(K,\cE)\to\Fun(K,\cB)$ is a categorical fibration of $\infty$-categories.
By \cite[{Definition~4.4.1.4, \href{https://kerodon.net/tag/01ES}{Tag\nobreakspace 01ES}}]{Lur18}, \cite[{Corollary~4.4.1.8, \href{https://kerodon.net/tag/01EV}{Tag\nobreakspace 01EV}}]{Lur18}, and \cite[{Proposition~4.5.6.1, \href{https://kerodon.net/tag/01FR}{Tag\nobreakspace 01FR}}]{Lur18}, the equivalence $\eta\colon p\circ F\xrightarrow{\simeq}G$ lifts to an equivalence $\widetilde\eta\colon F\xrightarrow{\simeq}F'$ in $\Fun(K,\cE)$ with $p\circ\widetilde\eta=\eta$, and in particular $p\circ F'=G$.
\end{proof}

\needspace{4\baselineskip}
\begin{proposition}[Exit presentations compute the exit-path functor]
\label{prop:exit-stratified-map-principle-system}
Let $n\geq0$, let $\mathcal Q$ be a small poset, let $D\colon N(\mathcal Q)\to\Esc^{\Inert}_{\bullet,0}$ be a strict map of simplicial sets with induced functor $\bar D\colon N(\mathcal Q)\to\mathcal B=(\PastR[+]{n})^{\Inert}$, let $X_\bullet$ be a nested system over $\mathcal Q$, and let $(\Phi_\tau)$ be an exit presentation of $D$ by $X_\bullet$ (\lk{definition.20.4.7}{Definition\nobreakspace 20.4.7\null }).
Then $(\Phi_\tau)$ induces an equivalence of cocartesian fibrations
\[
  \widehat\Phi\colon\ExSec\mathop{\times}_{\mathcal B}N(\mathcal Q)\xrightarrow{\;\simeq\;}\Exit_{\mathcal Q}(X_\bullet)
  \qquad\text{over }N(\mathcal Q)
\]
(\lk{theorem.20.4.25}{Theorem\nobreakspace 20.4.25\null }, \lk{construction.20.4.20}{Construction\nobreakspace 20.4.20\null }).
Consequently, $\Exit_n\circ\bar D$ (\lk{construction.20.5.1}{Construction\nobreakspace 20.5.1\null }) is equivalent in $\Fun(N(\mathcal Q),\CatInf)$ to $q\mapsto\Exit(X_q)$ with inclusion transitions, with component $\Exit(\Phi_{(q)})$ at every $q\in\mathcal Q$.
\end{proposition}
\begin{proof}[prf:exit-stratified-map-principle-system]
Regard $N(\mathcal Q)$ as a bisimplicial set constant in the external $p$-direction, so that $D\colon N(\mathcal Q)\to\Esc^{\Inert}_{\bullet,\bullet}$ is a strict map of bisimplicial sets.

\emph{Step~1: postcomposition with $\Phi_\tau$ sends exit sections into $\Fun_{/N(\mathcal Q)}(\Delta^m,\Exit_{\mathcal Q}(X_\bullet))^{\simeq}$.}
Fix $m,p\geq0$.
An $(m,p)$-simplex of the strict pullback $\ExSec_{\bullet,\bullet}\times_{\Esc^{\Inert}_{\bullet,\bullet}}N(\mathcal Q)$ is a pair $(\tau,x)$ with $\tau=(q_0\leq\cdots\leq q_m)\in N(\mathcal Q)_m$ and $(D(\tau)\times\Delta^p,x)\in\ExSec_{m,p}$ of dimension tuple $a=(a_0\leq\cdots\leq a_m)\in N([n])_m$.
Define $y\colon\abs{\Delta^m}\times\abs{\Delta^p}\to X_{q_m}$ by $y(t,u)=\Phi_\tau(x(t,u),t)$.
By~\lk{section*.2447}{\textup{{\textup  {(2)}}\null }} and~\lk{section*.2448}{\textup{{\textup  {(3)}}\null }}, for every $0\leq j\leq m$ and every $(t,u)\in\Row_j^m\times\abs{\Delta^p}$, we have $y(t,u)\in X_{q_j}$ and $d_{q_m}(y(t,u))=a_j$.

We define a simplicial map $\widehat y\colon\Delta^m\times\Delta^p\to\Exit_{\mathcal Q}(X_\bullet)$ over $\tau\circ\pr_1$.
For every $\ell\geq0$, send every $\ell$-simplex $(\alpha,\beta)\colon[\ell]\to[m]\times[p]$ of $\Delta^m\times\Delta^p$ to $(\tau\circ\alpha,\gamma)$, where $\gamma(\lambda)=y(\abs{\alpha}(\lambda),\abs{\beta}(\lambda))$ for $\lambda\in\abs{\Delta^\ell}$.
For every $0\leq r\leq\ell$ and every $\lambda\in\Row_r^\ell$, \lk{lemma.11.4.9}{Lemma\nobreakspace 11.4.9\null } gives $\abs{\alpha}(\lambda)\in\Row_{\alpha(r)}^m$.
Hence $\gamma(\Row_r^\ell)\subseteq X_{q_{\alpha(r)}}$, with constant dimension $a_{\alpha(r)}$ there.
Because $a_{\alpha(0)}\leq\cdots\leq a_{\alpha(\ell)}$, $\gamma$ is an exit simplex of $X_{q_{\alpha(\ell)}}$ satisfying the row condition, so $(\tau\circ\alpha,\gamma)\in\Exit_{\mathcal Q}(X_\bullet)_\ell$.
These assignments commute with the simplicial operators of $\Delta^m\times\Delta^p$, so $\widehat y$ is a $p$-simplex of $\Fun_{/N(\mathcal Q)}(\Delta^m,\Exit_{\mathcal Q}(X_\bullet))$ over $\tau$.
For every $0\leq j\leq m$ and all $0\leq s<s'\leq p$, the restriction of $\widehat y$ to $\{j\}\times\Delta^{\{s,s'\}}$ is a path in $X_{q_j}$ of constant dimension $a_j$, hence an equivalence in the fibre $\Exit(X_{q_j})$ (\lk{theorem.A.12.1}{Theorem\nobreakspace A.12.1\null }, \lk{section*.2473}{Lemma\nobreakspace 20.4.21\null \nobreakspace\textup{{\textup  {(ii)}}\null }}).
The projection $p_X$ is a categorical fibration (\lk{section*.2472}{Lemma\nobreakspace 20.4.21\null \nobreakspace\textup{{\textup  {(i)}}\null }}, \cite[{Corollary~5.3.3.16, \href{https://kerodon.net/tag/046Y}{Tag\nobreakspace 046Y}}]{Lur18}, \cite[{Corollary~5.6.7.5, \href{https://kerodon.net/tag/029G}{Tag\nobreakspace 029G}}]{Lur18}, \cite[{Proposition~4.5.6.1, \href{https://kerodon.net/tag/01FR}{Tag\nobreakspace 01FR}}]{Lur18}), and $\Fun(\Delta^m,N(\mathcal Q))$ is the nerve of a poset, whose only equivalences are identities.
Therefore a morphism in the fibre $\Fun_{/N(\mathcal Q)}(\Delta^m,\Exit_{\mathcal Q}(X_\bullet))$ over $\tau$ is an equivalence there if and only if it is an equivalence in $\Fun(\Delta^m,\Exit_{\mathcal Q}(X_\bullet))$, hence if and only if it is a pointwise equivalence (\lk{proposition.A.1.6}{Proposition\nobreakspace A.1.6\null }).
Thus $\widehat y\in\Fun_{/N(\mathcal Q)}(\Delta^m,\Exit_{\mathcal Q}(X_\bullet))^{\simeq}_p$.

\emph{Step~2: $(\tau,x)\mapsto\widehat y$ is a strict map of bisimplicial sets $\widetilde\Phi_{\bullet,\bullet}$ over $N(\mathcal Q)$.}
For all $\ell,p'\geq0$ and all monotone maps $\alpha\colon[\ell]\to[m]$ and $\rho\colon[p']\to[p]$, property~\lk{section*.2446}{\textup{{\textup  {(1)}}\null }} gives, for every $(t',u')\in\abs{\Delta^\ell}\times\abs{\Delta^{p'}}$,
\begin{equations*}[rL]
  \Phi_{\alpha^*\tau}\bigl(x(\abs{\alpha}(t'),\abs{\rho}(u')),\,t'\bigr)
  &=\Phi_\tau\bigl(x(\abs{\alpha}(t'),\abs{\rho}(u')),\,\abs{\alpha}(t')\bigr)\\
  &=y\bigl(\abs{\alpha}(t'),\abs{\rho}(u')\bigr).
\end{equations*}
Hence $(\tau,x)\mapsto\widehat y$ defines a strict map of bisimplicial sets over $N(\mathcal Q)$,
\begin{equations*}[rL]
  \widetilde\Phi_{\bullet,\bullet}\colon\ExSec_{\bullet,\bullet}\times_{\Esc^{\Inert}_{\bullet,\bullet}}N(\mathcal Q)
  &\longrightarrow\mathcal N_{\bullet,\bullet},\\
  \mathcal N_{m,p}
  &:=\coprod_{\tau\in N(\mathcal Q)_m}\Fun_{/N(\mathcal Q)}\bigl(\Delta^m,\Exit_{\mathcal Q}(X_\bullet)\bigr)^{\simeq}_p,
\end{equations*}
strictly intertwining $\dim_{\mathrm{rel}}$ with $d_{\Exit}$.

\emph{Step~3: $\widetilde\Phi_{\bullet,\bullet}$ realizes to a functor $\widehat\Phi$ over $N(\mathcal Q)$ preserving cocartesian edges.}
By \lk{section*.2443}{Lemma\nobreakspace 20.4.4\null \nobreakspace\textup{{\textup  {(ii)}}\null }}, realizing in $p$ computes the pullback $\ExSec_\bullet\times_{\mathcal B_\bullet}G_\infty(N(\mathcal Q))$ on the left.
On the right, $\Fun(\Delta^m,\Exit_{\mathcal Q}(X_\bullet))^{\simeq}$ is the coproduct of its fibres over $\tau\in N(\mathcal Q)_m$ because the only equivalences of $\Fun(\Delta^m,N(\mathcal Q))$ are identities, so $\abs{\mathcal N_{\bullet,\bullet}}=G_\infty(\Exit_{\mathcal Q}(X_\bullet))$.
Under \lk{theorem.A.3.6}{Theorem\nobreakspace A.3.6\null }, $\abs{\widetilde\Phi_{\bullet,\bullet}}$ corresponds to a functor $\widehat\Phi_0\colon\ExSec\times_{\mathcal B}N(\mathcal Q)\to\Exit_{\mathcal Q}(X_\bullet)$ with $p_X\circ\widehat\Phi_0\simeq\pr_2$.
Since $p_X$ is a categorical fibration (\lk{section*.2472}{Lemma\nobreakspace 20.4.21\null \nobreakspace\textup{{\textup  {(i)}}\null }}, \cite[{Corollary~5.3.3.16, \href{https://kerodon.net/tag/046Y}{Tag\nobreakspace 046Y}}]{Lur18}, \cite[{Corollary~5.6.7.5, \href{https://kerodon.net/tag/029G}{Tag\nobreakspace 029G}}]{Lur18}, \cite[{Proposition~4.5.6.1, \href{https://kerodon.net/tag/01FR}{Tag\nobreakspace 01FR}}]{Lur18}), \lk{lemma.20.5.2}{Lemma\nobreakspace 20.5.2\null } supplies a functor $\widehat\Phi\simeq\widehat\Phi_0$ with $p_X\circ\widehat\Phi=\pr_2$ strictly.
Because every equivalence in $N(\mathcal Q)$ is an identity, the equivalence $\widehat\Phi_0\simeq\widehat\Phi$ has fibrewise components.
Since $\widetilde\Phi_{\bullet,\bullet}$ intertwines $\dim_{\mathrm{rel}}$ with $d_{\Exit}$, $\widehat\Phi$ sends $p$-cocartesian edges (degenerate image under $\dim_{\mathrm{rel}}$) to $p_X$-cocartesian edges (degenerate image under $d_{\Exit}$; \lk{section*.2479}{Theorem\nobreakspace 20.4.25\null \nobreakspace\textup{{\textup  {(ii)}}\null }}, \lk{section*.2473}{Lemma\nobreakspace 20.4.21\null \nobreakspace\textup{{\textup  {(ii)}}\null }}).

\emph{Step~4: $\widehat\Phi$ is a fibrewise equivalence, hence straightens to the desired equivalence.}
Fix $q\in\mathcal Q$.
For every $m\geq0$, property~\lk{section*.2446}{\textup{{\textup  {(1)}}\null }} gives $\Phi_{s_0^m(q)}(z,t)=\Phi_{(q)}(z)$ for every $(z,t)\in\R^n\times\abs{\Delta^m}$.
For $n=0$, the fibre of $\ExSec\times_{\mathcal B}N(\mathcal Q)$ over $q$ is $\Delta^0=\Exit(\R^0,D(q))$.
For $n\geq1$, $(D(q),\R^n,\id)$ is a staircase presentation of length~$0$ (\lk{definition.20.4.18}{Definition\nobreakspace 20.4.18\null }), so \lk{lemma.20.4.22}{Lemma\nobreakspace 20.4.22\null } and \lk{section*.2478}{Theorem\nobreakspace 20.4.25\null \nobreakspace\textup{{\textup  {(i)}}\null }} identify the fibre of $\ExSec\times_{\mathcal B}N(\mathcal Q)$ over $q$ with $\Exit(\R^n,D(q))$ by the identity on sections.
In both cases, $\widehat\Phi$ acts on the fibre over $q$ by $\Exit(\Phi_{(q)})$, which is a categorical equivalence by~\lk{section*.2449}{\textup{{\textup  {(4)}}\null }}.
By the dual of \cite[{Theorem~5.1.6.1, \href{https://kerodon.net/tag/023M}{Tag\nobreakspace 023M}}]{Lur18}, $\widehat\Phi$ is a categorical equivalence over $N(\mathcal Q)$, hence an equivalence of cocartesian fibrations.
Straightening (\lk{section*.2473}{Lemma\nobreakspace 20.4.21\null \nobreakspace\textup{{\textup  {(ii)}}\null }}, dual of \cite[{Theorem~3.2.0.1}]{Lur09}) yields the asserted equivalence in $\Fun(N(\mathcal Q),\CatInf)$.
\end{proof}

\begin{corollary}[Exit presentations into subspaces of a single space]
\label{cor:exit-exit-presentation-subspaces}
Let $n\geq0$, let $\mathcal Q$ be a small poset, let $D\colon N(\mathcal Q)\to\Esc^{\Inert}_{\bullet,0}$ be a strict map with induced functor $\bar D\colon N(\mathcal Q)\to\mathcal B=(\PastR[+]{n})^{\Inert}$, let $(X,d_X)$ be a conically $[n]$-stratified space, and let $K=(K_q)_{q\in\mathcal Q}$ be a monotone family of conically $[n]$-stratified subspaces of $X$ (\lk{definition.20.4.6}{Definition\nobreakspace 20.4.6\null }).
Suppose given continuous maps $\Phi_\tau\colon\R^n\times\abs{\Delta^m}\to X$, one for each $m\geq0$ and each $\tau=(q_0\leq\cdots\leq q_m)\in N(\mathcal Q)_m$, satisfying conditions~\lk{section*.2446}{\textup{{\textup  {(1)}}\null }}--\lk{section*.2449}{\textup{{\textup  {(4)}}\null }} of \lk{definition.20.4.7}{Definition\nobreakspace 20.4.7\null } for $X_q=(K_q,d_X|_{K_q})$ (with $d_X$ in place of $d_{q_m}$).
Then $(\Phi_\tau)$ induces an equivalence of cocartesian fibrations $\ExSec\times_{\mathcal B}N(\mathcal Q)\xrightarrow{\simeq}\Exit_{\mathcal Q}(K,X)$ over $N(\mathcal Q)$ (\lk{construction.20.4.20}{Construction\nobreakspace 20.4.20\null }) and hence an equivalence $\Exit_n\circ\bar D\simeq(q\mapsto\Exit(K_q,d_X))$ in $\Fun(N(\mathcal Q),\CatInf)$ with component $\Exit(\Phi_{(q)})$ at every $q\in\mathcal Q$.
\end{corollary}
\begin{proof}[prf:exit-exit-presentation-subspaces]
Set $X_q=(K_q,d_X|_{K_q})$ for every $q\in\mathcal Q$; then $X_\bullet$ is a nested system over $\mathcal Q$ with $\Exit_{\mathcal Q}(X_\bullet)=\Exit_{\mathcal Q}(K,X)$ (\lk{definition.20.4.6}{Definition\nobreakspace 20.4.6\null }, \lk{construction.20.4.20}{Construction\nobreakspace 20.4.20\null }).
For every $m\geq0$ and every $\tau=(q_0\leq\cdots\leq q_m)\in N(\mathcal Q)_m$, since $\abs{\Delta^m}=\bigcup_{j=0}^m\Row_j^m$ and $K_{q_j}\subseteq K_{q_m}$ for all $0\leq j\leq m$, condition~\lk{section*.2448}{\textup{{\textup  {(3)}}\null }} gives $\Phi_\tau(\R^n\times\abs{\Delta^m})\subseteq K_{q_m}$, so $\Phi_\tau$ factors continuously through the subspace $X_{q_m}\subseteq X$.
Thus $(\Phi_\tau)$ is an exit presentation of $D$ by $X_\bullet$, and \lk{proposition.20.5.3}{Proposition\nobreakspace 20.5.3\null } gives the asserted equivalences.
\end{proof}

\needspace{4\baselineskip}
\begin{proposition}[The exit-path functor computes exit paths of diagrams and zooms]
\label{prop:exit-exit-functor}
Let $n\geq0$, put $\mathcal B=(\PastR[+]{n})^{\Inert}$, and let $\Exit_n\colon\mathcal B\to\CatInf$ be the exit-path functor (\lk{construction.20.5.1}{Construction\nobreakspace 20.5.1\null }).
\begin{enumerate}[label=\textup{(\roman*)}]
  \item\ilb{item:exit-exit-functor-individual-diagrams}
    For every $Y\in\mathcal B$, $\Exit_n(Y)\simeq\Exit(\R^n,Y)$ in $\CatInf$.
  \item\ilb{item:exit-exit-functor-zooms}
    For every $Y\in\PastR{n}_0$, every admissible PL flag chart $e\colon\R^n\to\R^n$ of $Y$, and every zoom parameter $\varphi\in\mathcal Z_1(e)_0$ ending at $\id_{\R^n}$ (\lk{definition.18.3.1}{Definition\nobreakspace 18.3.1\null }, \lk{section*.2266}{Definition\nobreakspace 18.3.2\null \nobreakspace\textup{{\textup  {(2)}}\null }}, \lk{definition.18.4.4}{Definition\nobreakspace 18.4.4\null }), $\Exit_n$ sends the zoom $Z(e,\varphi)\colon e^*Y\inertto Y$ to $\Exit(e)\colon\Exit(\R^n,e^*Y)\to\Exit(\R^n,Y)$.
  \item\ilb{item:exit-exit-functor-transport-along-moduli-paths}
    Let $V\in\Past^+(\FlagR{n}\times\Delta^1)$ represent a path from $Y_0$ to $Y_1$ in $\mathcal B^{\simeq}$.
    If $J\colon Y_0\times\Delta^1\xrightarrow{\cong}V$ is a normalized stratified PL external splitting (\lk{theorem.18.2.6}{Theorem\nobreakspace 18.2.6\null }) with endpoint maps $J_{v_r}=\pr_{\R^n}J(-,v_r)$ ($r\in\{0,1\}$) and $J_{v_0}=\id_{\R^n}$, then the path acts by $\Exit(J_{v_1})$ under~\lk{section*.2484}{\textup{{\textup  {(i)}}\null }}.
    This action is independent of $J$ up to natural equivalence.
\end{enumerate}
Hence the corresponding descriptions hold for $\Exit_n^{\op}$ after taking opposites.
\end{proposition}
\begin{proof}[prf:exit-exit-functor]
For $n=0$, $\mathcal B\simeq\{\bullet\}$ and $\Exit(\R^0,\ast)=\Delta^0$, so all three assertions hold; assume $n\geq1$.

\emph{Assertion~\lk{section*.2484}{\textup{{\textup  {(i)}}\null }}.}
Take the staircase presentation $(Y,\R^n,\id)$ of length~$0$ (\lk{definition.20.4.18}{Definition\nobreakspace 20.4.18\null }).
Unstraightening commutes with base change: this is the dual of \cite[{Proposition~3.2.1.4(2)--(3)}]{Lur09}, after passing to right adjoints and deriving.
Hence $\Exit_n(Y)\simeq\ExSec\times_{\mathcal B}\{Y\}$, which is equivalent to $\Exit_{[0]}(\R^n,Y)=\Exit(\R^n,Y)$ by \lk{lemma.20.4.23}{Lemma\nobreakspace 20.4.23\null } at $k=0$.

\emph{Assertion~\lk{section*.2485}{\textup{{\textup  {(ii)}}\null }}.}
The zoom family $Z(e,\varphi)=\Phi_\varphi^*(Y;\Omega_e)\in\Esc^{\Inert}_{1,0}$ (\lk{construction.18.3.3}{Construction\nobreakspace 18.3.3\null }, \lk{lemma.18.3.10}{Lemma\nobreakspace 18.3.10\null }) has nested open sets $U_0=e(\R^n)\subseteq U_1=\R^n$ and PL flag isomorphism $\Phi_\varphi\colon\R^n\times\DSt{1}\xrightarrow{\cong}\Omega_e$ over $\DSt{1}$.
By \lk{section*.2443}{Lemma\nobreakspace 20.4.4\null \nobreakspace\textup{{\textup  {(ii)}}\null }}, \lk{lemma.20.4.22}{Lemma\nobreakspace 20.4.22\null }, and \lk{theorem.A.3.6}{Theorem\nobreakspace A.3.6\null }, postcomposition with $\Phi_\varphi$ identifies the pullback cocartesian fibration $\ExSec\times_{\mathcal B}\Delta^1\to\Delta^1$ along $Z(e,\varphi)$ over $\Delta^1$ with $p_U\colon\Exit_{[1]}(U_\bullet,Y)\to\Delta^1$, acting on the fibre over $0$ by $\Exit(e)\colon\Exit(\R^n,e^*Y)\xrightarrow{\cong}\Exit(e(\R^n),Y)$ and on the fibre over $1$ by $\Exit(\varphi(-,1))=\id_{\Exit(\R^n,Y)}$.
Because $p_U\colon\Exit_{[1]}(U_\bullet,Y)\to\Delta^1$ straightens to the inclusion $\Exit(e(\R^n),Y)\hookrightarrow\Exit(\R^n,Y)$ (\lk{section*.2473}{Lemma\nobreakspace 20.4.21\null \nobreakspace\textup{{\textup  {(ii)}}\null }}), conjugating by these two fibre identifications yields $\Exit_n(Z(e,\varphi))\simeq\Exit(e)$.

\emph{Assertion~\lk{section*.2486}{\textup{{\textup  {(iii)}}\null }}.}
Let $V\in\Esc^{\Inert}_{0,1}=\Past^+(\FlagR{n}\times\Delta^1)$ from $Y_0$ to $Y_1$ have normalized external splitting $J\colon Y_0\times\Delta^1\xrightarrow{\cong}V$ with $J_{v_0}=\id_{\R^n}$, and write $J_s(z)=\pr_{\R^n}J(z,s)$ for $(z,s)\in\R^n\times\abs{\Delta^1}$.
For every $m\geq0$, $s_0^m(V)=V\times\DSt{m}\in\Esc^{\Inert}_{m,1}$ is the path in $\Esc^{\Inert}_{m,\bullet}$ from $s_0^m(Y_0)$ to $s_0^m(Y_1)$ representing the equivalence in $\mathcal B^{\simeq}$.
The stratified PL isomorphism $J\times\id_{\DSt{m}}\colon(Y_0\times\DSt{m})\times\Delta^1\xrightarrow{\cong}s_0^m(V)$ defines a strict isomorphism of Kan fibrations over $\Delta^1$, natural in $[m]\in\Delta^{\op}$,
\[
  \Theta_m\colon\pi_m^{-1}\bigl(s_0^m(Y_0)\bigr)\times\Delta^1\xrightarrow{\;\cong\;}\ExSec_{m,\bullet}\times_{\Esc^{\Inert}_{m,\bullet}}\Delta^1,
\]
where the pullback is taken along $s_0^m(V)\colon\Delta^1\to\Esc^{\Inert}_{m,\bullet}$, given on every $p$-simplex $((s_0^m(Y_0)\times\Delta^p,x),\alpha)$ ($p\geq0$, $\alpha\colon[p]\to[1]$) by
\begin{equations*}[rL]
  \Theta_m\bigl((s_0^m(Y_0)\times\Delta^p,x),\alpha\bigr)
  &=\Bigl(\bigl((\id_{\DSt{m}}\times\abs{\alpha})^*s_0^m(V),\,y\bigr),\,\alpha\Bigr),\\
  y(t,q)&:=J_{\abs{\alpha}(q)}\bigl(x(t,q)\bigr).
\end{equations*}
At $v_0$ this isomorphism is $\id$, and at $v_1$ it is postcomposition with $J_{v_1}$, which under \lk{lemma.20.4.22}{Lemma\nobreakspace 20.4.22\null } (for the length-$0$ staircase presentation $(Y_0,\R^n,\id)$) is $\Fun(\Delta^m,\Exit(J_{v_1}))^{\simeq}$.
Thus transport along $V$ is $\Exit(J_{v_1})$ on $\Exit_n$.
For every other normalized splitting $J'$, the stratum-preserving isotopy $(z,s)\mapsto(J_s^{-1}\circ J'_s)(z)$ on $(\R^n,Y_0)$ joins $\id_{\R^n}$ to $J_{v_1}^{-1}\circ J'_{v_1}$, giving $\Exit(J'_{v_1})\simeq\Exit(J_{v_1})$ by \lk{lemma.20.3.5}{Lemma\nobreakspace 20.3.5\null }.
\end{proof}

\begin{corollary}[The cores of exit paths are the strata]
\label{cor:exit-exit-functor-cores}
Let $n\geq0$, put $\mathcal B=(\PastR[+]{n})^{\Inert}$, and let $\Exit_n\colon\mathcal B\to\CatInf$ be the exit-path functor (\lk{construction.20.5.1}{Construction\nobreakspace 20.5.1\null }).
\begin{enumerate}[label=\textup{(\roman*)}]
  \item\ilb{item:exit-exit-functor-stratum-decomposition-maximal-subgroupoid}
    For every $Y\in\mathcal B$, the inclusions $\Sing(\Str_k(Y))\to\Exit(\R^n,Y)^{\simeq}$ ($0\leq k\leq n$) induce an equivalence, natural in $Y\in\mathcal B$,
    \[
      \Exit_n(Y)^{\simeq}\;\simeq\;\Exit_n^{\op}(Y)^{\simeq}\;\simeq\;\coprod_{k=0}^n\Sing\bigl(\Str_k(Y)\bigr),
    \]
    on which each zoom $Z(e,\varphi)$ (\lk{definition.18.4.4}{Definition\nobreakspace 18.4.4\null }) acts by $\Sing(e)\colon\Sing(\Str_k(e^*Y))\to\Sing(\Str_k(Y))$.
  \item\ilb{item:exit-exit-functor-cores-kan}
    For $n\geq1$ and every $0\leq k\leq n$, over $\PastR{n}_0\simeq\PastR[+]{n}_0$, the left fibration classifying $Y\mapsto\Sing(\Str_k(Y))$ is presented by the degree-$0$ Kan fibration
    \[
      \pi_0^{(k)}\colon\ExSec^{(k)}_{0,\bullet}\longrightarrow\Esc^{\Inert}_{0,\bullet}=\Past^+(\FlagR{n}\times\Delta^\bullet)
    \]
    (\lk{construction.20.4.2}{Construction\nobreakspace 20.4.2\null }, \lk{section*.2443}{Lemma\nobreakspace 20.4.4\null \nobreakspace\textup{{\textup  {(ii)}}\null }}), whose $p$-simplices are pairs $(E,x)$ of $E\in\Past^+(\FlagR{n}\times\Delta^p)$ and a continuous section $x\colon\abs{\Delta^p}\to\R^n$ with $x(q)\in\Str_k(i_q^*E)$ for every $q\in\abs{\Delta^p}$.
\end{enumerate}
\end{corollary}
\begin{proof}[prf:exit-exit-functor-cores]
For $n=0$, $\mathcal B\simeq\{\bullet\}$ and both sides of~\lk{section*.2488}{\textup{{\textup  {(i)}}\null }} are $\ast$; assume $n\geq1$.
Since $(\cC^{\op})^{\simeq}\simeq\cC^{\simeq}$ for every $\cC\in\CatInf$, \lk{section*.2479}{Theorem\nobreakspace 20.4.25\null \nobreakspace\textup{{\textup  {(ii)}}\null }} and \lk{lemma.20.3.4}{Lemma\nobreakspace 20.3.4\null } give the natural coproduct decomposition $\Exit_n(-)^{\simeq}\simeq\Exit_n^{\op}(-)^{\simeq}\simeq\coprod_{k=0}^n\Sing(\Str_k(-))$ classified by $\coprod_{k=0}^n\ExSec^{(k)}\to\mathcal B$, on which every zoom $Z(e,\varphi)$ of $Y\in\PastR{n}_0$ acts by $\Sing(e)\colon\Sing(\Str_k(e^*Y))\to\Sing(\Str_k(Y))$ by \lk{section*.2485}{Proposition\nobreakspace 20.5.5\null \nobreakspace\textup{{\textup  {(ii)}}\null }}.
Over the space $\mathcal B^{\simeq}=\abs{\Esc^{\Inert}_{0,\bullet}}\simeq\PastR{n}_0$ (\lk{corollary.19.6.4}{Corollary\nobreakspace 19.6.4\null }), restricting the left fibration $\ExSec^{(k)}\to\mathcal B$ to $\mathcal B^{\simeq}$ yields a left fibration of spaces, presented in simplicial degree~$0$ by the Kan fibration $\pi_0^{(k)}\colon\ExSec^{(k)}_{0,\bullet}\to\Esc^{\Inert}_{0,\bullet}=\Past^+(\FlagR{n}\times\Delta^\bullet)$ (\lk{construction.20.4.2}{Construction\nobreakspace 20.4.2\null }, \lk{section*.2443}{Lemma\nobreakspace 20.4.4\null \nobreakspace\textup{{\textup  {(ii)}}\null }}).
Its $p$-simplices are pairs $(E,x)$ of $E\in\Past^+(\FlagR{n}\times\Delta^p)$ and a continuous map $x\colon\abs{\Delta^p}\to\R^n$ satisfying $d_E(x(q),q)=n-k$, that is, $x(q)\in\Str_k(i_q^*E)$, for every $q\in\abs{\Delta^p}$.
\end{proof}

\begin{proposition}[On a strict box chain, exit paths form the diagram of open inclusions]
\label{prop:exit-exit-functor-box-chains}
Let $n\geq1$, let $\mathcal Q$ be a finite poset, let $\tau\colon N_{\mathrm{semi}}(\mathcal Q)\to(\sNest_{0,\bullet})_0$ be a strict semi-simplicial map with $\tau(q)=(B_q,E_q)$, and let $D_\tau\colon N(\mathcal Q)\to(\PastR[+]{n})^{\Inert}$ be the box-chain functor (\lk{definition.20.4.16}{Definition\nobreakspace 20.4.16\null }).
Then $\Exit_n\circ D_\tau$ (\lk{construction.20.5.1}{Construction\nobreakspace 20.5.1\null }) is equivalent in $\Fun(N(\mathcal Q),\CatInf)$ to the strict diagram of open inclusions
\[
  N(\mathcal Q)\longrightarrow\CatInf,
  \qquad
  q\longmapsto\Exit\bigl(\operatorname{int}(B_q),E_q\bigr).
\]
At each $q\in\mathcal Q$, the component is the composite
\[
  \Exit_n\bigl(D_\tau(q)\bigr)
  \xrightarrow{\;\simeq\;}
  \Exit_n\bigl(\operatorname{ext}(E_q\|_{B_q^-})\bigr)
  \xrightarrow{\;\simeq\;}
  \Exit\bigl(\R^n,\operatorname{ext}(E_q\|_{B_q^-})\bigr)
  \xrightarrow{\;\Exit(\chi_q)\;}
  \Exit\bigl(\operatorname{int}(B_q),E_q\bigr),
\]
with $B_q^-$ and $\chi_q$ as in \lk{construction.20.4.9}{Construction\nobreakspace 20.4.9\null }.
Hence the same holds for $\Exit_n^{\op}\circ D_\tau$ after taking opposites.
\end{proposition}
\begin{proof}[prf:exit-exit-functor-box-chains]
Keep the notation of \lk{construction.20.4.9}{Construction\nobreakspace 20.4.9\null } and \lk{definition.20.4.11}{Definition\nobreakspace 20.4.11\null }.
For every $q\in\mathcal Q$, set $X_q=\operatorname{int}(B_q)$ with $d_q=d_{Y_q}|_{\operatorname{int}(B_q)}$.
Each $(X_q,d_q)$ is conically $[n]$-stratified (\lk{lemma.11.2.36}{Lemma\nobreakspace 11.2.36\null }, \lk{lemma.20.3.4}{Lemma\nobreakspace 20.3.4\null }).
For all $q\leq q'$ in $\mathcal Q$, we have $X_q\subseteq X_{q'}$, and $d_{q'}|_{X_q}=d_q$ by \lk{section*.2451}{Lemma\nobreakspace 20.4.8\null \nobreakspace\textup{{\textup  {(ii)}}\null }}.
Hence $X_\bullet$ is a nested system over $\mathcal Q$ (\lk{definition.20.4.6}{Definition\nobreakspace 20.4.6\null }).
Since $Y_q$ agrees with $E_q$ on $\operatorname{int}(B_q)$, we have $\Exit(X_q)=\Exit(\operatorname{int}(B_q),E_q)$.
For every $m\geq0$ and every $\gamma=(q_0\leq\cdots\leq q_m)\in N(\mathcal Q)_m$, define the spatial projection $\overline\Phi_\gamma\colon\R^n\times\abs{\Delta^m}\to X_{q_m}$ by $\overline\Phi_\gamma(z,t)=\Phi_{\gamma,t}(z)$ (\lk{lemma.20.4.10}{Lemma\nobreakspace 20.4.10\null }).
We verify that $(\overline\Phi_\gamma)$ is an exit presentation of $D^{\mathrm{st}}\colon N(\mathcal Q)\to\Esc^{\Inert}_{\bullet,0}$ (\lk{section*.2460}{Lemma\nobreakspace 20.4.12\null \nobreakspace\textup{{\textup  {(i)}}\null }}) by $X_\bullet$ (\lk{definition.20.4.7}{Definition\nobreakspace 20.4.7\null }):
\begin{enumerate}[label=\textup{(\arabic*)}]
  \item condition~\lk{section*.2446}{\textup{{\textup  {(1)}}\null }} holds by \lk{section*.2461}{Lemma\nobreakspace 20.4.12\null \nobreakspace\textup{{\textup  {(ii)}}\null }};
  \item condition~\lk{section*.2447}{\textup{{\textup  {(2)}}\null }} holds because $d_{D^{\mathrm{st}}(\gamma)}(z,t)=d_{Y_{q_m}}(\Phi_{\gamma,t}(z))$ for every $(z,t)\in\R^n\times\abs{\Delta^m}$ (\lk{lemma.20.4.10}{Lemma\nobreakspace 20.4.10\null });
  \item condition~\lk{section*.2448}{\textup{{\textup  {(3)}}\null }} holds because $\overline\Phi_\gamma(\R^n\times\Row_j^m)=X_{q_j}$ for every $0\leq j\leq m$ (\lk{lemma.20.4.10}{Lemma\nobreakspace 20.4.10\null });
  \item condition~\lk{section*.2449}{\textup{{\textup  {(4)}}\null }} holds because for every $q\in\mathcal Q$, $\overline\Phi_{(q)}=\chi_q\colon\R^n\xrightarrow{\cong}\operatorname{int}(B_q)$ is a stratified PL flag isomorphism with $d_q\circ\chi_q=d_{D^{\mathrm{st}}((q))}$ (\lk{section*.2462}{Lemma\nobreakspace 20.4.12\null \nobreakspace\textup{{\textup  {(iii)}}\null }}), so $\Exit(\chi_q)$ is an isomorphism of simplicial sets.
\end{enumerate}
Applying \lk{proposition.20.5.3}{Proposition\nobreakspace 20.5.3\null } gives an equivalence $\Exit_n\circ\bar D^{\mathrm{st}}\simeq(q\mapsto\Exit(\operatorname{int}(B_q),E_q))$ in $\Fun(N(\mathcal Q),\CatInf)$ with component $\Exit(\chi_q)$ at every $q\in\mathcal Q$ under \lk{section*.2484}{Proposition\nobreakspace 20.5.5\null \nobreakspace\textup{{\textup  {(i)}}\null }}.
By \lk{proposition.20.4.17}{Proposition\nobreakspace 20.4.17\null }, $\Exit_n\circ D_\tau\simeq\Exit_n\circ\bar D^{\mathrm{st}}$, with $D^{\mathrm{st}}((q))=\operatorname{ext}(E_q\|_{B_q^-})$ by \lk{section*.2462}{Lemma\nobreakspace 20.4.12\null \nobreakspace\textup{{\textup  {(iii)}}\null }}.
\end{proof}

\section{The Exit-Path Theorem}\label{sec:exit-exit-theorem}

Initial points of geometric atoms (\lk{lemma.20.6.1}{Lemma\nobreakspace 20.6.1\null }) determine a contractibly unique natural transformation $\omega\colon\Win(-)\Rightarrow\Exit_n^{\op}(-)$ (\lk{proposition.20.6.2}{Proposition\nobreakspace 20.6.2\null }).
Compatibility with identity extensions (\lk{lemma.20.6.5}{Lemma\nobreakspace 20.6.5\null }), binary composites (\lk{lemma.20.6.8}{Lemma\nobreakspace 20.6.8\null }), and atoms (\lk{proposition.20.6.11}{Proposition\nobreakspace 20.6.11\null }) proves the Exit-Path Theorem (\lk{theorem.20.6.12}{Theorem\nobreakspace 20.6.12\null }).
Hence strata identify with generators (\lk{corollary.20.6.13}{Corollary\nobreakspace 20.6.13\null }).

\begin{lemma}[The initial points of an atom are its central stratum]
\label{lem:exit-atom-initial-exit}
Let $n\geq0$, let $0\leq k\leq n$, and let $A\in\AtomR{n}$ be $k$-atomic (\lk{definition.20.2.2}{Definition\nobreakspace 20.2.2\null }).
Then the initial objects of $\Exit_n(A)\simeq\Exit(\R^n,A)$ (\lk{section*.2484}{Proposition\nobreakspace 20.5.5\null \nobreakspace\textup{{\textup  {(i)}}\null }}) are the points of the unique codimension-$k$ stratum $\Str_k(A)$, and they span the contractible Kan complex $\Sing(\Str_k(A))\simeq\ast$.
Equivalently, the terminal objects of $\Exit_n^{\op}(A)\simeq\Exit(\R^n,A)^{\op}$ are the points of $\Str_k(A)$.
\end{lemma}
\begin{proof}[prf:exit-atom-initial-exit]
By \lk{definition.20.2.2}{Definition\nobreakspace 20.2.2\null }, $A$ lies in the path component of a cylindrical $k$-cone $C\times\R^{n-k}$, whose apex stratum is $\{o\}\times\R^{n-k}$ (\lk{definition.20.2.1}{Definition\nobreakspace 20.2.1\null }).
Every stratum of $C\times\R^{n-k}$ has the form $S\times\R^{n-k}$ for a stratum $S$ of $C$, of dimension $\dim S+(n-k)$, so $d_{C\times\R^{n-k}}(x,y)=d_C(x)+(n-k)$ for every $(x,y)\in\R^k\times\R^{n-k}$.
Since $d\mapsto d+(n-k)$ is an order embedding $[k]\hookrightarrow[n]$, a continuous map $(f_1,f_2)\colon\abs{\Delta^m}\to\R^k\times\R^{n-k}$ is an $[n]$-exit simplex of $C\times\R^{n-k}$ if and only if $f_1$ is a $[k]$-exit simplex of $C$.
Hence the projections define a strict isomorphism of simplicial sets
\[
  \Exit\bigl(\R^k\times\R^{n-k},\,C\times\R^{n-k}\bigr)\;\xrightarrow{\;\cong\;}\;\Exit(\R^k,C)\times\Sing(\R^{n-k}).
\]
Since $\Sing(\R^{n-k})$ is a contractible Kan complex, $(x,y)$ is initial in $\Exit(\R^n,C\times\R^{n-k})$ if and only if $x$ is initial in $\Exit(\R^k,C)$.

When $k=0$, $C\times\R^n=\GlobeR{0}{n}$ is unstratified, so $\Exit(\R^n,\GlobeR{0}{n})=\Sing(\R^n)$ and every point of $\R^n=\{o\}\times\R^n=\Str_0(\GlobeR{0}{n})$ is initial.
Assume $k\geq1$, and let $\widehat C\in\Norm_{k,0,0}$ be the normal model of $C$ (\lk{theorem.13.8.11}{Theorem\nobreakspace 13.8.11\null }).
Since $C$ is a geometric $k$-atom, \lk{corollary.15.1.39}{Corollary\nobreakspace 15.1.39\null }, \lk{definition.15.1.11}{Definition\nobreakspace 15.1.11\null }, and \lk{lemma.15.1.38}{Lemma\nobreakspace 15.1.38\null } give a face-preserving stratified PL homeomorphism $\phi\colon\operatorname{RAtom}(\partial\widehat C)\xrightarrow{\cong}\widehat C$ on $D^k$ sending $0$ to the unique $0$-dimensional interior stratum of $\widehat C$ (\lk{lemma.15.1.37}{Lemma\nobreakspace 15.1.37\null }), where $\operatorname{RAtom}(\partial\widehat C)=\overline\Cone_{D^k}(\Ang(\partial\widehat C))$ (\lk{construction.15.1.10}{Construction\nobreakspace 15.1.10\null }).
Let $L=\Ang(\partial\widehat C)$, a compact space, and for $y\in L$ let $S_y$ be the stratum of $L$ containing $y$.
By \lk{section*.1620}{Lemma\nobreakspace 13.12.2\null \nobreakspace\textup{{\textup  {(i)}}\null }} and \lk{lemma.20.3.4}{Lemma\nobreakspace 20.3.4\null }, $L$ is conically stratified by dimension over $[k-1]$, which we identify with $[k]_{>0}$ by $j\mapsto j+1$, so that $d_L(y)=1+\dim(S_y)$.
The following three stratified homeomorphisms identify $(\R^k,C)$ as a $[k]$-stratified space with the open cone $C(L)$ (\lk{definition.20.3.3}{Definition\nobreakspace 20.3.3\null }) and carry its cone point $o_L$ to~$o$:
\begin{enumerate}[label=\textup{(\arabic*)}]
  \item the radial homeomorphism $C(L)\xrightarrow{\cong}(\mathring D^k,\operatorname{RAtom}(\partial\widehat C)|_{\mathring D^k})$ with $o_L\mapsto0$ and $[s,y]\mapsto sy$;
  \item the restriction of $\phi$ to $\mathring D^k$;
  \item the PL homeomorphism $\varrho^{-k}\colon(\mathring D^k,\widehat C^\circ)\xrightarrow{\cong}(\R^k,C)$ (\lk{notation.13.6.7}{Notation\nobreakspace 13.6.7\null }, \lk{definition.13.8.4}{Definition\nobreakspace 13.8.4\null }, \lk{theorem.13.8.11}{Theorem\nobreakspace 13.8.11\null }).
\end{enumerate}
By \lk{corollary.20.3.8}{Corollary\nobreakspace 20.3.8\null }, $o$ is initial in $\Exit(\R^k,C)$.
Because every equivalence in $\Exit(\R^k,C)$ lies in a single stratum (\lk{theorem.A.12.1}{Theorem\nobreakspace A.12.1\null }) and $\{o\}$ is a singleton stratum (\lk{lemma.15.1.37}{Lemma\nobreakspace 15.1.37\null }), $o$ is the unique initial object of $\Exit(\R^k,C)$, and $\{o\}\times\R^{n-k}$ is the unique codimension-$k$ stratum of $C\times\R^{n-k}$.

By \lk{theorem.18.1.1}{Theorem\nobreakspace 18.1.1\null } and \lk{section*.2279}{Theorem\nobreakspace 18.4.2\null \nobreakspace\textup{{\textup  {(i)}}\null }}, there is an edge $V\in\Past^+(\FlagR{n}\times\Delta^1)$ from $C\times\R^{n-k}$ to $A$.
Choose a normalized stratified PL external splitting of $V$ (\lk{theorem.18.2.6}{Theorem\nobreakspace 18.2.6\null }).
Its endpoint homeomorphism maps $\{o\}\times\R^{n-k}$ onto the unique codimension-$k$ stratum $\Str_k(A)$, and by \lk{section*.2486}{Proposition\nobreakspace 20.5.5\null \nobreakspace\textup{{\textup  {(iii)}}\null }} it transports the initial objects of $\Exit(\R^n,C\times\R^{n-k})$ onto those of $\Exit_n(A)\simeq\Exit(\R^n,A)$.
Hence the initial objects of $\Exit_n(A)$ are the points of $\Str_k(A)$, spanning $\Sing(\Str_k(A))\simeq\Sing(\R^{n-k})\simeq\ast$; passing to opposites gives the final assertion.
\end{proof}

\begin{proposition}[Contractibly unique comparison from windows to exit paths]
\label{prop:exit-comparison-transformation}
Let $n\geq0$ and put $\mathcal B=(\PastR[+]{n})^{\Inert}$.
There exists a contractibly unique natural transformation
\[
  \omega\colon\Win(-)\Longrightarrow\Exit_n^{\op}(-)
  \qquad\text{in }\Fun(\mathcal B,\CatInf)
\]
carrying the identity window $\id_A$ of every $k$-atomic object $A\in\AtomR{n}$ ($0\leq k\leq n$; \lk{definition.20.2.2}{Definition\nobreakspace 20.2.2\null }) to a terminal object of $\Exit_n^{\op}(A)\simeq\Exit(\R^n,A)^{\op}$, that is, to a point of $\Str_k(A)$ (\lk{lemma.20.6.1}{Lemma\nobreakspace 20.6.1\null }).
For every $k$-atomic window $f\colon A\inertto Y$ (\lk{definition.20.2.3}{Definition\nobreakspace 20.2.3\null }) represented by a zoom $Z(e,\varphi)$ (\lk{definition.18.3.1}{Definition\nobreakspace 18.3.1\null }, \lk{definition.18.4.4}{Definition\nobreakspace 18.4.4\null }), $\omega_Y(f)$ is equivalent to $e(o_A)\in\Str_k(Y)$ for every $o_A\in\Str_k(A)$.
\end{proposition}
\begin{proof}[prf:exit-comparison-transformation]
Let $\ExSec^{\op}\to\mathcal B$ and $\mathscr W\to\mathcal B$ be the cocartesian fibrations classifying $\Exit_n^{\op}$ and $\Win$.
Because $\Win(Y)=\AtomR{n}\times_{\mathcal B}\mathcal B_{/Y}$, $\mathscr W=\AtomR{n}\times_{\mathcal B}\Fun(\Delta^1,\mathcal B)\xrightarrow{\ev_1}\mathcal B$ is the free cocartesian fibration on $\AtomR{n}\hookrightarrow\mathcal B$ (dual of \cite[{Theorem~4.5}]{HGN17}), so restriction along $A\mapsto(A,\id_A)$ gives
\[
  \Map_{\Fun(\mathcal B,\CatInf)}\bigl(\Win(-),\Exit_n^{\op}(-)\bigr)
  \;\xrightarrow{\;\simeq\;}\;
  \Map_{(\CatInf)_{/\AtomR{n}}}\bigl(\AtomR{n},\ExSec^{\op}|_{\AtomR{n}}\bigr).
\]
Let $\mathrm{pr}\colon\mathscr T\to\AtomR{n}$ be the restriction of $\ExSec^{\op}|_{\AtomR{n}}\to\AtomR{n}$ to the full subcategory $\mathscr T\hookrightarrow\ExSec^{\op}|_{\AtomR{n}}$ spanned by pairs $(A,x)$ with $x$ terminal in $\Exit_n^{\op}(A)$ (initial in $\Exit(\R^n,A)$).
For every $k$-atomic object $A\in\AtomR{n}$, the terminal objects of $\Exit_n^{\op}(A)$ span the contractible Kan complex $\Sing(\Str_k(A))\simeq\ast$ (\lk{lemma.20.6.1}{Lemma\nobreakspace 20.6.1\null }).
Thus $\mathrm{pr}\colon\mathscr T\to\AtomR{n}$ is essentially surjective with contractible fibres.
For $(A,x),(A',x')\in\mathscr T$ and $\alpha\colon A\to A'$ in $\AtomR{n}$, the fibre of $\mathrm{pr}$ on mapping spaces over $\alpha$ is $\Map_{\Exit(\R^n,A')}(x',\Exit_n(\alpha)(x))\simeq\ast$ (dual of \cite[{Proposition~5.1.3.11, \href{https://kerodon.net/tag/01U8}{Tag\nobreakspace 01U8}}]{Lur18}) because $x'$ is initial in $\Exit(\R^n,A')$.
Hence $\mathrm{pr}\colon\mathscr T\xrightarrow{\simeq}\AtomR{n}$ is an equivalence, so its space of sections is contractible, yielding the contractibly unique $\omega\colon\Win(-)\Rightarrow\Exit_n^{\op}(-)$.
By naturality of $\omega$ along $f=Z(e,\varphi)\colon A\inertto Y$ and \lk{section*.2485}{Proposition\nobreakspace 20.5.5\null \nobreakspace\textup{{\textup  {(ii)}}\null }}, $\omega_Y(f)\simeq\Exit_n^{\op}(f)(\omega_A(\id_A))\simeq e(o_A)\in\Str_k(Y)$.
\end{proof}

\begin{lemma}[Atomic slices are conservative and preserve colimits]
\label{lem:exit-win-colimits}
Let $n\geq0$.
The atomic slice functor
\[
  (\Atom_n)_{/-}\colon\Cpd_n\longrightarrow\CatInf,
  \qquad
  X\longmapsto(\Atom_n)_{/X},
\]
is conservative and preserves all small colimits.
\end{lemma}
\begin{proof}[prf:exit-win-colimits]
Put $\mathcal A=\Atom_n$.
By \lk{theorem.3.3.12}{Theorem\nobreakspace 3.3.12\null }, $\Cpd_n\simeq\PSh(\mathcal A)$ with small colimits computed atomwise.
For the presheaf $F(a)=\Map_{\Cpd_n}(a,X)$, the category of elements over $\mathcal A$ is $(\Atom_n)_{/X}$.
Its projection is the right fibration obtained by pulling back $(\Cpd_n)_{/X}\to\Cpd_n$ along $\mathcal A\hookrightarrow\Cpd_n$, and straightens to $F$ (\lk{proposition.A.1.2}{Proposition\nobreakspace A.1.2\null }).
Viewing $F$ as a functor $\mathcal A^{\op}\to\CatInf$, this is also its Cartesian unstraightening.
By the Cartesian dual of the oplax-colimit formula \cite[{Theorem~7.4}]{HGN17}, its total category is the lax colimit of $F$, with fixed weight $a\mapsto\mathcal A_{/a}$.
The inclusion $\Spa\hookrightarrow\CatInf$ is left adjoint to the core functor, and products with the fixed weight preserve colimits by Cartesian closure of $\CatInf$.
The lax colimit therefore preserves small colimits in $F$, as required.

To see that $(\Atom_n)_{/-}$ is conservative, let $f\colon X\to X'$ be a morphism in $\Cpd_n\simeq\PSh(\Atom_n)$ such that the induced functor on categories of elements is an equivalence in $\CatInf$.
Let $f_*$ be the right-fibration unstraightening of $f$ in $(\CatInf)_{/\Atom_n}$.
Equivalences in a slice are detected in the underlying category, so $f_*$ is an equivalence over $\Atom_n$. Pullback to each $A\in\Atom_n$ gives an equivalence on fibres. Straightening (\lk{proposition.A.1.2}{Proposition\nobreakspace A.1.2\null }) identifies these fibre maps with the components of $f$ in $\PSh(\Atom_n)$, so $f$ is an equivalence.
\end{proof}

\begin{notation}[Diagrams without codimension-$n$ points and dimension superscripts]
\label{not:exit-no-top-points}
Let $n\geq1$.
Write $(\PastR[+]{n})^{\Inert,\geq1}\hookrightarrow(\PastR[+]{n})^{\Inert}$ for the replete full subcategory spanned by those escaping pasting diagrams $Y$ with $\Str_n(Y)=\varnothing$, and write $\NestR{n}^{\geq1}[0,\bullet]=\abs{\sNest^{\geq1}_{0,\bullet}(n)}\in\Fun(\Delta_{\inj}^{\op},\Spa)$ (\lk{definition.17.6.1}{Definition\nobreakspace 17.6.1\null }, \lk{lemma.17.6.3}{Lemma\nobreakspace 17.6.3\null }).
When ambient dimensions vary, a superscript $(d)$ on $\Win$, $\omega$, $\mathcal B=(\PastR[+]{d})^{\Inert}$, $\Esc^{\Inert}$, $\ExSec$, and $\Exit_d$ indicates the ambient dimension~$d$.
\end{notation}

\begin{lemma}[Product with a line identifies diagrams without codimension-$n$ points]
\label{lem:exit-identity-sieve}
Let $n\geq1$, and use \lk{notation.20.6.4}{Notation\nobreakspace 20.6.4\null }.
\begin{enumerate}[label=\textup{(\roman*)}]
  \item\ilb{item:exit-identity-sieve-product-line} Product with $\R$ in the last coordinate defines an equivalence of $\infty$-categories
  \[
    -\times\R\colon(\PastR[+]{n-1})^{\Inert}\xrightarrow{\;\simeq\;}(\PastR[+]{n})^{\Inert,\geq1},
    \qquad
    Y_0\longmapsto Y_0\times\R.
  \]
  \item\ilb{item:exit-identity-sieve-compatibility-windows-exits-extension} For every $Y_0\in\PastR[+]{n-1}$, the composite
  \begin{equations*}[rL]
      \Win^{(n-1)}(Y_0)
      &\xrightarrow[\;\simeq\;]{\;(-\times\R)_*\;}\Win^{(n)}(Y_0\times\R)\\
      &\xrightarrow{\;\omega^{(n)}_{Y_0\times\R}\;}\Exit(\R^n,Y_0\times\R)^{\op}
      \xrightarrow[\;\simeq\;]{\;\Exit(\pr_{<n})^{\op}\;}\Exit(\R^{n-1},Y_0)^{\op}
    \end{equations*}
  is naturally equivalent to $\omega^{(n-1)}_{Y_0}$ (\lk{proposition.20.6.2}{Proposition\nobreakspace 20.6.2\null }).
\end{enumerate}
\end{lemma}
\begin{proof}[prf:exit-identity-sieve]
\emph{The product-line functor.}
Let $k,p\geq0$ and $E_0\in\Past^+(\FlagR{n-1}\times\DSt{k}\times\Delta^p)$; we first check that $E_0\times\R$, the product in the last spatial coordinate, lies in $\Past^+(\FlagR{n}\times\DSt{k}\times\Delta^p)$.
For every $0\leq r\leq k$ and every point of $E_0\times\R$ over $S=\Row_r^k\times\Delta^p$, the product of a row chart of $E_0$ with $\id_\R$ is a row chart of $E_0\times\R$ of spatial dimension shifted by $+1$ (\lk{definition.13.2.16}{Definition\nobreakspace 13.2.16\null }, \lk{corollary.13.4.44}{Corollary\nobreakspace 13.4.44\null }), so $E_0\times\R$ is a flagged-stratified family.
For every $(t,q)\in\DSt{k}\times\Delta^p$, the fibre of $E_0\times\R$ is $(i_{(t,q)}^*E_0)\times\R$.
If $n=1$, this is the line with a single stratum, and every positive number is an end radius.
If $n\geq2$, let $h$ be a PL flag homeomorphism compactifying $i_{(t,q)}^*E_0$ (\lk{section*.1506}{Definition\nobreakspace 13.6.4\null \nobreakspace\textup{{\textup  {(1)}}\null }}); then $h\times\id_\R$ compactifies $(i_{(t,q)}^*E_0)\times\R$ (\lk{lemma.13.6.14}{Lemma\nobreakspace 13.6.14\null }).
So every fibre of $E_0\times\R$ is flag-compact.
Over every row $S=\Row_r^k\times\Delta^p$, we have $(E_0\times\R)_S^{\leq0}=\varnothing$, and for every $1\leq i\leq n-1$, $(E_0\times\R)_S^{\leq i}=(E_0)_S^{\leq i-1}\times\R$, on which $(\last_i,\pr_S)$ is conjugate to $(\last_{i-1},\pr_S)\times\id_\R$ and therefore proper (\lk{section*.1507}{Definition\nobreakspace 13.6.4\null \nobreakspace\textup{{\textup  {(2)}}\null }}); hence $E_0\times\R\in\Past^+(\FlagR{n}\times\DSt{k}\times\Delta^p)$ (\lk{definition.13.6.4}{Definition\nobreakspace 13.6.4\null }).
Every inert connected component of $\Esc^{\Inert,(n-1)}_{1,\bullet}$ contains a zoom $Z(e,\varphi)$ (\lk{section*.2284}{Definition\nobreakspace 18.4.5\null \nobreakspace\textup{{\textup  {(2)}}\null }}), which maps to the zoom $Z(e\times\id_\R,\varphi\times\id_\R)$ on $\R^n$ (\lk{construction.18.3.3}{Construction\nobreakspace 18.3.3\null }, \lk{lemma.18.3.10}{Lemma\nobreakspace 18.3.10\null }).
Because $E_0\mapsto E_0\times\R$ commutes with directed and external base changes, it preserves connected components in degree $k=1$ and therefore defines a strict bisimplicial map $-\times\R\colon\Esc^{\Inert,(n-1)}_{\bullet,\bullet}\to\Esc^{\Inert,(n)}_{\bullet,\bullet}$ (\lk{definition.20.4.1}{Definition\nobreakspace 20.4.1\null }, \lk{section*.2442}{Lemma\nobreakspace 20.4.4\null \nobreakspace\textup{{\textup  {(i)}}\null }}).

Each object of the image has no codimension-$n$ stratum, so this map takes values in $(\PastR[+]{n})^{\Inert,\geq1}$.
Every inert arrow $X\inertto Y$ of $\PastR[+]{n}$ induces a map $\Sing(\Str_n(X))\to\Sing(\Str_n(Y))$ (\lk{section*.2488}{Corollary\nobreakspace 20.5.6\null \nobreakspace\textup{{\textup  {(i)}}\null }}), so $\Str_n(Y)=\varnothing$ implies $\Str_n(X)=\varnothing$.
Hence $(\PastR[+]{n})^{\Inert,\geq1}$ is a sieve in $(\PastR[+]{n})^{\Inert}$.

\emph{Base case $n=1$.}
Here $(\PastR[+]{0})^{\Inert}\simeq\{\bullet\}$ and $(\PastR[+]{1})^{\Inert,\geq1}$ is spanned by $\GlobeR{0}{1}$, which corresponds to $[0]\in\Delta_{\Inert}$ with trivial endomorphisms; this proves~\lk{section*.2495}{\textup{{\textup  {(i)}}\null }}.
Both window categories are terminal by~\lk{section*.2495}{\textup{{\textup  {(i)}}\null }}, and the exit categories are the singular complexes of the line and the point, so~\lk{section*.2496}{\textup{{\textup  {(ii)}}\null }} follows.

Assume $n\geq2$.
By the Segal condition, it suffices to check this functor in degrees zero and one.
We compute those degrees in the fixed-box model.
Let $\sNest^{\geq1}_{0,b}(n)\subseteq\sNest_{0,b}(n)$ and $\sNest^{\mathrm{fix},\geq1}_{0,b}(n)\subseteq\sNest^{\mathrm{fix}}_{0,b}(n)$ be the unions of components with empty codimension-$n$ stratum (\lk{construction.17.6.2}{Construction\nobreakspace 17.6.2\null }, \lk{lemma.17.6.3}{Lemma\nobreakspace 17.6.3\null }, \lk{section*.1556}{Proposition\nobreakspace 13.10.1\null \nobreakspace\textup{{\textup  {(i)}}\null }}).

\emph{Step~1: the fixed-box maps compare with product with a line.}
For all $a,b\geq0$, define
\[
  \widetilde i_{a,b}\colon\sNest_{a,b}(n-1)\times\operatorname{BoxCh}_b(1)\longrightarrow\sNest_{a,b}(n),
  \qquad
  \bigl((\mathbf B',E'),\mathbf J\bigr)\longmapsto(\mathbf B'\times\mathbf J,E'\times J_b).
\]
To see that $\widetilde i_{a,b}$ is well defined, choose charts lifting $\mathbf B'$ and $\mathbf J$ (\lk{lemma.17.1.26}{Lemma\nobreakspace 17.1.26\null }), and let $E''$ be the pullback of $E'$ along the first.
Along the product chart, $E'\times J_b$ pulls back to $E''\times[-(b+1),b+1]_{\mathrm{st}}$, which is a normal family by \lk{proposition.13.8.17}{Proposition\nobreakspace 13.8.17\null }.
For $1\leq j\leq b$, let $\eta<1$ be a collar width of $D_j^{n-1}$ in $E''$.
The interval factor is constant on $[-j-\eta,j+\eta]$, so the product is invariant in the last coordinate there and keeps the face invariances of $E''$.
Hence $D_j^n$ is collared in it with width $\eta$ (\lk{definition.17.1.6}{Definition\nobreakspace 17.1.6\null }), and $\widetilde i_{a,b}$ takes values in $\sNest_{a,b}(n)$ (\lk{definition.17.1.20}{Definition\nobreakspace 17.1.20\null }).

Let $(\mathbf B',E_0)\in(\CoreCh_k(n-1))_p$ and $\mathbf J\in(\operatorname{BoxCh}_k(1))_p$.
For every $0\leq r\leq k$, put $F'_r=E_0\|_{B'_r\times\{e_r\}}$ (\lk{definition.19.2.1}{Definition\nobreakspace 19.2.1\null }).
Then $(\mathbf B'\times\mathbf J,E_0\times\R)$ satisfies~\textup{(S-Box)} by the definition of $\widetilde i_{a,b}$.
For every $0\leq r\leq k$, fibrewise collars of $B'_r$ in $E_0|_{\R^{n-1}\times\Delta^{[r,k]}\times\Delta^p}$ (\lk{section*.2328}{Definition\nobreakspace 19.2.1\null \nobreakspace\textup{\textup  {(S-Col)}\null }}) together with global $x_n$-invariance of $E_0\times\R$ give fibrewise collars of $B'_r\times J_r$ in $(E_0\times\R)|_{\R^n\times\Delta^{[r,k]}\times\Delta^p}$, verifying~\textup{(S-Col)}.
By \lk{section*.2222}{Lemma\nobreakspace 17.6.4\null \nobreakspace\textup{{\textup  {(ii)}}\null }}, $\operatorname{ext}(F'_r\times J_r)=\operatorname{ext}(F'_r)\times\R$, which verifies~\textup{(S-Esc)}.
Hence $(\mathbf B'\times\mathbf J,E_0\times\R)\in(\CoreCh_k(n))_p$ (\lk{definition.19.2.1}{Definition\nobreakspace 19.2.1\null }).
This lift commutes strictly with $\pi_{\mathrm{Esc}}$, yielding $E_0\mapsto E_0\times\R$, and for all $a,b\geq0$ and every $(\alpha,\beta)\in(\mathrm{St}_k^{\mathrm{semi}})_{a,b}$ it satisfies
\[
  \mathrm{ev}_{k;(\alpha,\beta)}(\mathbf B'\times\mathbf J,E_0\times\R)
  =\widetilde i_{a,b}\bigl(\mathrm{ev}_{k;(\alpha,\beta)}(\mathbf B',E_0),\,\beta^*\mathbf J\bigr)
\]
(\lk{construction.19.2.5}{Construction\nobreakspace 19.2.5\null }).
In degrees $k=0,1$ the comparison projections of \lk{theorem.19.6.1}{Theorem\nobreakspace 19.6.1\null } and \lk{lemma.17.3.26}{Lemma\nobreakspace 17.3.26\null } therefore identify the strict escape map with the span
\[
  \sNest_{0,k}(n-1)
  \xleftarrow[\;\simeq\;]{\;\pr_1\;}
  \sNest_{0,k}(n-1)\times\operatorname{BoxCh}_k(1)
  \xrightarrow{\;\widetilde i_{0,k}\;}
  \sNest^{\geq1}_{0,k}(n)
\]
after realization.
The left map is an equivalence because $\operatorname{BoxCh}_k(1)$ is contractible (\lk{lemma.17.1.26}{Lemma\nobreakspace 17.1.26\null }).

\emph{Step~2: it suffices to show that $i_1$ is a weak equivalence.}
By \lk{section*.2075}{Construction\nobreakspace 17.1.15\null \nobreakspace\textup{{\textup  {(2)}}\null }}, $\Chart_b^{\mathrm{box}}(n)=\Chart_b^{\mathrm{box}}(n-1)\times\Chart_b^{\mathrm{box}}(1)$.
Hence for $b=0,1$ the comparison map $\widetilde i_{0,b}$ corresponds in the fixed-box model to $i_b\colon\sNest^{\mathrm{fix}}_{0,b}(n-1)\to\sNest^{\mathrm{fix},\geq1}_{0,b}(n)$, $E_0\mapsto E_0\times[-(b+1),b+1]$.
At $b=0$, $i_0\colon\Norm_{n-1,0}\xrightarrow{\simeq}\Norm^{\geq1}_{n,0}$ is a weak equivalence by \lk{theorem.14.3.10}{Theorem\nobreakspace 14.3.10\null }.
In degree one it remains to show that $i_1\colon\sNest^{\mathrm{fix}}_{0,1}(n-1)\to\sNest^{\mathrm{fix},\geq1}_{0,1}(n)$ is a weak equivalence.

\emph{Step~3: pullback by $z\mapsto\min(z,w)$ preserves the inner collars.}
Let $E\in(\sNest^{\mathrm{fix},\geq1}_{0,1}(n))_p$ on $D_2^n$ have inner $D_1^n$-collar width $2\eta<\tfrac14$.
For $w\in[0,2]$, let $E^w$ be the pullback of $E_{\mathrm{cont}}$ by $m_w(x',z)=(x',\min(z,w))$ on $D_2^n$ (refined by $\{z=\pm2\}$), obtained by rescaling the minimum deformation of \lk{construction.14.3.8}{Construction\nobreakspace 14.3.8\null } and \lk{lemma.14.3.9}{Lemma\nobreakspace 14.3.9\null } from $D_1^n$ to $D_2^n$ by the factor~$2$ and restricting to $w\in[0,2]$.
Fix a face $(J,\epsilon)\in\cF_n$ of $D_1^n$ and $w\in[0,2]$; we show that $E^w$ is $J$-invariant on the face collar $W_{J,\eta}^\epsilon(D_1^n)\times\Delta^p$ (\lk{definition.17.1.4}{Definition\nobreakspace 17.1.4\null }):
\begin{enumerate}[label=\textup{(\arabic*)}]
  \item If $n\notin J$, then for every $(x',z)\in W_{J,\eta}^\epsilon(D_1^n)$ we have $\abs{\min(z,w)}\leq\abs{z}<1$ (since $w\geq0$ and $\abs{z}<1$) and $m_w$ fixes $x'$, so $m_w(W_{J,\eta}^\epsilon(D_1^n))\subseteq W_{J,2\eta}^\epsilon(D_1^n)$; since $E$ is $J$-invariant on $W_{J,2\eta}^\epsilon(D_1^n)\times\Delta^p$, $E^w$ is $J$-invariant on $W_{J,\eta}^\epsilon(D_1^n)\times\Delta^p$.
  \item If $n\in J$ and $\epsilon_n=-$, then for every $(x',z)\in W_{J,\eta}^\epsilon(D_1^n)$ we have $z\in(-1-\eta,-1+\eta)\subset(-\infty,0]\leq w$, so $m_w|_{W_{J,\eta}^\epsilon(D_1^n)}=\id$; hence $E^w$ agrees with $E$ on $W_{J,\eta}^\epsilon(D_1^n)\times\Delta^p$, which is $J$-invariant.
  \item If $n\in J$, $\epsilon_n=+$, and $w\geq1-\eta$, then for every $(x',z)\in W_{J,\eta}^\epsilon(D_1^n)$ we have $z\in(1-\eta,1+\eta)$ and hence $\min(z,w)\in[1-\eta,1+\eta)\subset(1-2\eta,1+2\eta)$, while $m_w$ fixes $x'$; thus $m_w(W_{J,\eta}^\epsilon(D_1^n))\subseteq W_{J,2\eta}^\epsilon(D_1^n)$, where $E$ is $J$-invariant, so $E^w$ is $J$-invariant on $W_{J,\eta}^\epsilon(D_1^n)\times\Delta^p$.
  \item If $n\in J$, $\epsilon_n=+$, and $w<1-\eta$, then for every $(x',z)\in W_{J,\eta}^\epsilon(D_1^n)$ we have $z>1-\eta>w$, so $m_w(x',z)=(x',w)$ is independent of $z$.
  When $J=\{n\}$, this gives $\{n\}$-invariance of $E^w$ on $W_{\{n\},\eta}^+(D_1^n)\times\Delta^p$; when $J'=J\setminus\{n\}\neq\varnothing$, we have $w\in[0,1-\eta)\subset(-1,1)$ and hence $(x',w)\in W_{J',\eta}^{\epsilon|_{J'}}(D_1^n)\subseteq W_{J',2\eta}^{\epsilon|_{J'}}(D_1^n)$, where $E$ is $J'$-invariant, so $E^w$ is $J$-invariant on $W_{J,\eta}^\epsilon(D_1^n)\times\Delta^p$.
\end{enumerate}
Hence $D_1^n$ is collared in $E^w$ with width $\eta$ (\lk{definition.17.1.6}{Definition\nobreakspace 17.1.6\null }).

\emph{Step~4: pullback by $\clamp_w$ is a deformation retraction onto the image of $i_1$.}
Reflection of $z$ (\lk{lemma.16.3.2}{Lemma\nobreakspace 16.3.2\null }) gives the corresponding deformation by $z\mapsto\max(z,-w)$, which also preserves the inner collars by Step~3.
Compose the two deformations with independent parameters, halving the common inner collar width to $\eta/2$, and pull back along their diagonal (\lk{section*.1553}{Theorem\nobreakspace 13.9.1\null \nobreakspace\textup{{\textup  {(iv)}}\null }}).

For the composite, we need the continuation of the first deformed family across the faces $\{z=\pm2\}$ (\lk{section*.1655}{Construction\nobreakspace 14.3.8\null \nobreakspace\textup{{\textup  {(1)}}\null }}).
Let $H$ be the pullback of $E_{\mathrm{cont}}$ by $(x',z,w)\mapsto(x',\min(z,w))$, without added faces.
Choose $\delta\in(0,1)$ such that $E_{\mathrm{cont}}$ is constant in $z$ for $z<-2+\delta$ and for $z>2-\delta$.
For $z<-2+\tfrac\delta2$, the minimum fixes $z$.
For $z>2-\tfrac\delta2$, the minimum does not depend on $z$ if $w\leq2-\tfrac\delta2$, and otherwise it is greater than $2-\delta$.
So $H$ is constant in $z$ for $\abs z>2-\tfrac\delta2$, uniformly in $w$.
The continuation of the first deformed family agrees with $H$ for $\abs z<2$ and has the same constant extension to $\abs z=2$, so it is $H$.
The two pullbacks therefore compose before the faces $\{z=\pm2\}$ are added, and the resulting family is the pullback of $E_{\mathrm{cont}}$ by
\[
  \clamp_w\colon[-2,2]\longrightarrow[-2,2],
  \qquad
  z\longmapsto\max\{-w,\min(w,z)\},
\]
with the faces $\{z=\pm2\}$ added as in \lk{section*.1656}{Construction\nobreakspace 14.3.8\null \nobreakspace\textup{{\textup  {(2)}}\null }} (\lk{lemma.13.3.3}{Lemma\nobreakspace 13.3.3\null }\lk{section*.1381}{\textup{{\textup  {(i)}}\null }}, \lk{section*.1384}{\textup{{\textup  {(iv)}}\null }}).
At $w=2$ it is $E$, and at $w=0$ it is $(E|_{z=0})\times[-2,2]$.
Here $E|_{z=0}\in\sNest^{\mathrm{fix}}_{0,1}(n-1)$: its outer normality holds by \lk{section*.1657}{Lemma\nobreakspace 14.3.9\null \nobreakspace\textup{{\textup  {(i)}}\null }}, and its inner collars are the restrictions at $z=0$ of those of $E$.
Hence the family at $w=0$ is $i_1(E|_{z=0})$.
For every simplex $F$ of $\sNest^{\mathrm{fix}}_{0,1}(n-1)$, the continuation of $i_1(F)$ is independent of~$z$.
Its pullback by $(x',z,w)\mapsto(x',\clamp_w(z))$, with the faces $\{z=\pm2\}$ added again, is therefore the constant family on $i_1(F)$.
Both deformations commute with external base change (\lk{section*.1659}{Lemma\nobreakspace 14.3.9\null \nobreakspace\textup{{\textup  {(iii)}}\null }}, \lk{lemma.16.3.2}{Lemma\nobreakspace 16.3.2\null }).
Hence evaluation at $w=2(1-v)$ on each simplicial prism defines a simplicial deformation retraction of $\sNest^{\mathrm{fix},\geq1}_{0,1}(n)$ onto the image of the injective map $i_1$, and $i_1$ is a weak equivalence.
By Steps~1 and~2, the strict product-line map is an equivalence in degrees zero and one, and the Segal condition yields~\lk{section*.2495}{\textup{{\textup  {(i)}}\null }}.

\emph{Assertion~\lk{section*.2496}{\textup{{\textup  {(ii)}}\null }}.}
Product with $\R$ carries a cylindrical $k$-cone $C\times\R^{n-1-k}$ to the cylindrical $k$-cone $C\times\R^{n-k}$, so it preserves $k$-atomic objects (\lk{definition.20.2.1}{Definition\nobreakspace 20.2.1\null }, \lk{definition.20.2.2}{Definition\nobreakspace 20.2.2\null }).
Conversely, a cylindrical $n$-cone has a codimension-$n$ stratum, and the property $\Str_n(Y)=\varnothing$ is invariant along paths (\lk{section*.2488}{Corollary\nobreakspace 20.5.6\null \nobreakspace\textup{{\textup  {(i)}}\null }}).
So every atomic object of $(\PastR[+]{n})^{\Inert,\geq1}$ lies in the path component of $(C\times\R^{n-1-k})\times\R$ for some $k<n$ and some cylindrical $k$-cone $C\times\R^{n-1-k}$.
By~\lk{section*.2495}{\textup{{\textup  {(i)}}\null }}, product with $\R$ therefore identifies $\AtomR{n-1}$ with the atomic objects of $(\PastR[+]{n})^{\Inert,\geq1}$.
Since $(\PastR[+]{n})^{\Inert,\geq1}$ is a sieve, it contains every window into $Y_0\times\R$.
Passing to slices, we obtain a natural equivalence
\[
  (-\times\R)_*\colon\Win^{(n-1)}(Y_0)
  \xrightarrow{\;\simeq\;}\Win^{(n)}(Y_0\times\R).
\]

\emph{Step~5: dropping the last coordinate gives $\Exit_n^{\op}(-\times\R)\simeq\Exit_{n-1}^{\op}(-)$.}
Because $d_{E_0\times\R}((x',x_n),t,q)=d_{E_0}(x',t,q)+1$ for all $k,p\geq0$, every $E_0\in\Esc^{\Inert,(n-1)}_{k,p}$, and every $((x',x_n),t,q)\in\R^n\times\abs{\Delta^k}\times\abs{\Delta^p}$, dropping the last coordinate defines a strict bisimplicial map over $\Esc^{\Inert,(n-1)}_{\bullet,\bullet}$,
\[
  \pr_{<n}\colon(-\times\R)^*\ExSec^{(n)}_{\bullet,\bullet}\longrightarrow\ExSec^{(n-1)}_{\bullet,\bullet},
  \qquad
  \bigl(E_0,(x',x_n)\bigr)\longmapsto(E_0,x'),
\]
shifting every relative dimension by $-1$.
By \lk{section*.2443}{Lemma\nobreakspace 20.4.4\null \nobreakspace\textup{{\textup  {(ii)}}\null }}, realizing in the external degree $p$ computes the pullback $(-\times\R)^*\ExSec^{(n)}_\bullet\to\ExSec^{(n-1)}_\bullet$ over $\mathcal B^{(n-1)}_\bullet$.
Under \lk{theorem.A.3.6}{Theorem\nobreakspace A.3.6\null } in dimension one, this yields a functor $(-\times\R)^*\ExSec^{(n)}\to\ExSec^{(n-1)}$ over $\mathcal B^{(n-1)}$.
Because $\ExSec^{(n-1)}\to\mathcal B^{(n-1)}$ is a categorical fibration, \lk{lemma.20.5.2}{Lemma\nobreakspace 20.5.2\null } replaces it by a naturally equivalent functor lying strictly over $\mathcal B^{(n-1)}$.
On the pullback, $\dim_{\mathrm{rel}}$ takes values in $N([n]_{>0})$, and the order isomorphism $[n]_{>0}\cong[n-1]$, $a\mapsto a-1$, carries equal labels to equal labels.
The replacement changes no labels, because the only equivalences of a poset are identities.
So this functor preserves cocartesian edges (\lk{section*.2479}{Theorem\nobreakspace 20.4.25\null \nobreakspace\textup{{\textup  {(ii)}}\null }}).
Fix $Y_0\in\mathcal B^{(n-1)}$, and define $i_0\colon\R^{n-1}\to\R^n$ by $i_0(x')=(x',0)$.
Under the order isomorphism $[n]_{>0}\cong[n-1]$, both $\pr_{<n}$ and $i_0$ are stratified maps, with $\pr_{<n}\circ i_0=\id_{\R^{n-1}}$.
The homotopy $((x',x_n),s)\mapsto(x',(1-s)x_n)$ ($s\in[0,1]$) on $(\R^n,Y_0\times\R)$ is a homotopy over $[n]$ and yields $\Exit(i_0)\circ\Exit(\pr_{<n})\simeq\id$ (\lk{lemma.20.3.5}{Lemma\nobreakspace 20.3.5\null }).
Hence the fibre functor $\Exit(\pr_{<n})\colon\Exit(\R^n,Y_0\times\R)\to\Exit(\R^{n-1},Y_0)$ is a categorical equivalence for every~$Y_0$.
By the dual of \cite[{Theorem~5.1.6.1, \href{https://kerodon.net/tag/023M}{Tag\nobreakspace 023M}}]{Lur18} and straightening, this yields a natural equivalence
\[
  \Exit(\pr_{<n})^{\op}\colon\Exit_n^{\op}(-\times\R)\xrightarrow{\;\simeq\;}\Exit_{n-1}^{\op}(-).
\]

\emph{Step~6: the composite agrees with $\omega^{(n-1)}$.}
For every $0\leq k\leq n-1$ and every $k$-atomic object $A_0\in\AtomR{n-1}$, the composite $\Exit(\pr_{<n})^{\op}\circ\omega_{-\times\R}^{(n)}\circ(-\times\R)_*$ sends the identity window $\id_{A_0}$ to a point of $\Str_k(A_0)$, hence to a terminal object of $\Exit_{n-1}^{\op}(A_0)$ (\lk{lemma.20.6.1}{Lemma\nobreakspace 20.6.1\null }).
By contractible uniqueness in \lk{proposition.20.6.2}{Proposition\nobreakspace 20.6.2\null }, it agrees with $\omega^{(n-1)}$.
\end{proof}

\begin{definition}[Stratum and generator fibrations]
\label{def:exit-stratum-fibrations}
Let $n\geq0$ and $0\leq k\leq n$.
\begin{enumerate}[label=\textup{(\arabic*)}]
  \item\ilb{item:exit-stratum-fibrations-left-fibration} Let $\int\Str_k\to(\PastR[+]{n})^{\Inert}$ be the left fibration classifying the functor $Y\mapsto\Sing(\Str_k(Y))$ of \lk{section*.2488}{Corollary\nobreakspace 20.5.6\null \nobreakspace\textup{{\textup  {(i)}}\null }}.
  Its restriction to $\PastR{n}_0\simeq\PastR[+]{n}_0$ is the \emph{codimension-$k$ stratum bundle}.
  \item\ilb{item:exit-stratum-fibrations-generator-left-fibration} Let $\int\Gen_k\to(\Mol_n^+)^{\Inert}$ be the left fibration classifying $P\mapsto\Gen_k(P)$ (\lk{notation.2.1.4}{Notation\nobreakspace 2.1.4\null }, \lk{definition.7.2.39}{Definition\nobreakspace 7.2.39\null }).
  Its restriction to $\Mol_n^{\simeq}$ is the \emph{$k$-generator bundle}.
\end{enumerate}
\end{definition}

\begin{lemma}[Excision for the comparison on box covers]
\label{lem:exit-box-cover-comparison}
Let $n\geq1$, let $\mathcal Q$ be a finite poset, and let $\tau$ be a strict box chain on $\mathcal Q^{\triangleright}$ with box-chain functor $D_\tau$ (\lk{definition.20.4.16}{Definition\nobreakspace 20.4.16\null }).
Write $Y=D_\tau(\infty)$ for the apex, and $(B,E)$ for its box and family.
For each $q\in\mathcal Q$, write $B_q$ for its box.
Suppose there is a diagram of open sets $U_q$ in an open subset $U\subseteq\operatorname{int}(B)$ with the following properties, under the stratification induced by $E$.
\begin{enumerate}[label=\textup{(\roman*)}]
  \item For each $x\in U$, the nerve of $\{q\in\mathcal Q:x\in U_q\}$ is weakly contractible.
  \item The inclusions $\operatorname{int}(B_q)\hookrightarrow U_q$ induce equivalences on exit categories.
\end{enumerate}
Let $G$ be the colimit of $\Gen\circ\mol\circ D_\tau|_{\mathcal Q}$ in $\Cpd_n$, with its induced map to $\Gen(\mol Y)$.
If $\omega_{D_\tau(q)}$ (\lk{proposition.20.6.2}{Proposition\nobreakspace 20.6.2\null }) is an equivalence for every $q\in\mathcal Q$, the induced comparison
\[
  (\Atom_n)_{/G}\longrightarrow\Exit(U,E)^{\op}
\]
is an equivalence.
Its composite into $\Exit(\operatorname{int}(B),E)^{\op}$ agrees with $\omega_Y$ restricted along $(\Atom_n)_{/G}\to\Win(Y)$, after identifying the apex by its box chart.
\end{lemma}
\begin{proof}[prf:exit-box-cover-comparison]
By \lk{section*.2435}{Theorem\nobreakspace 20.2.5\null \nobreakspace\textup{{\textup  {(ii)}}\null }} and \lk{lemma.20.6.3}{Lemma\nobreakspace 20.6.3\null }, the colimit of $q\mapsto\Win(D_\tau(q))$ is $(\Atom_n)_{/G}$.
By \lk{proposition.20.5.7}{Proposition\nobreakspace 20.5.7\null }, $q\mapsto\Exit_n^{\op}(D_\tau(q))$ is the diagram of opposite exit categories of $\operatorname{int}(B_q)$.
The point condition gives the exit colimit for $q\mapsto U_q$ by \lk{theorem.A.12.2}{Theorem\nobreakspace A.12.2\null }, and the inclusions of (ii) identify its colimit with that of the box interiors.
Taking opposites preserves colimits, so the latter colimit of opposite exit categories is $\Exit(U,E)^{\op}$.
Naturality of the box-chain comparison and of $\omega$ (\lk{proposition.20.6.2}{Proposition\nobreakspace 20.6.2\null }) gives the square
\[
  \dg{189}{186.2833pt}{26.84717pt}{26.84717pt}
\]
The left arrow is the colimit of the equivalences $\omega_{D_\tau(q)}$.
\end{proof}

\begin{lemma}[The comparison is compatible with binary composites]
\label{lem:exit-exit-composites}
Let $n\geq1$, let $0\leq i<n$, and let $Y\in\PastR{n}_0$ satisfy $\mol Y\simeq Q\circ_iP$ along the common $i$-face $F=\partial_i^+P\simeq\partial_i^-Q\in\Mol_i$.
If $\omega_X\colon\Win(X)\to\Exit_n^{\op}(X)$ (\lk{proposition.20.6.2}{Proposition\nobreakspace 20.6.2\null }) is an equivalence whenever $\mol X$ lies in $\{P,Q,(\walkingid^{n-i})^*F\}$, then $\omega_Y$ is an equivalence.
\end{lemma}
\begin{proof}[prf:exit-exit-composites]
\emph{Step~1: the cut cocone.}
By \lk{lemma.19.8.9}{Lemma\nobreakspace 19.8.9\null }, we may assume that $Y$ is compact with end radius $R_0>0$ and admits a strong transverse cut $(c,\varepsilon)$ in direction $x_{i+1}$ whose cut cocone $\mathcal C(Y,c,\varepsilon)$ (\lk{definition.19.8.5}{Definition\nobreakspace 19.8.5\null }) maps under $\mol$ to the binary composite cocone
\[
  \dg{190}{112.20523pt}{26.08867pt}{26.08867pt}
\]
Choosing $M>\max\{R_0,\abs{c}+\varepsilon\}+3$ in \lk{construction.19.8.2}{Construction\nobreakspace 19.8.2\null } defines strictly nested closed boxes $B_0\boxin B_\pm\boxin D=[-M,M]^n$ with $\operatorname{int}(B_-)\cup\operatorname{int}(B_+)=(-(M-1),M-1)^n\subset(-M,M)^n=\operatorname{int}(D)$.
The generator diagram is a colimit in $\Cpd_n$ by \lk{section*.277}{Theorem\nobreakspace 3.2.3\null \nobreakspace\textup{{\textup  {(iii)}}\null }} and \lk{lemma.2.1.7}{Lemma\nobreakspace 2.1.7\null }.

\emph{Step~2: exit-path excision along the cut boxes.}
Let $\tau\colon N_{\mathrm{semi}}((\Lambda_0^2)^{\triangleright})\to(\sNest_{0,\bullet})_0$ be the strict box chain determined by the two triples $(B_0\boxin B_\pm\boxin D,Y\|_D)$, which have a common diagonal $(B_0\boxin D,Y\|_D)$.
By \lk{lemma.19.8.4}{Lemma\nobreakspace 19.8.4\null } and \lk{definition.19.8.5}{Definition\nobreakspace 19.8.5\null }, we may take $D_\tau=\mathcal C(Y,c,\varepsilon)$ for its box-chain functor (\lk{definition.20.4.16}{Definition\nobreakspace 20.4.16\null }).
Write $U=(-(M-1),M-1)^n$.
Take $U_\pm=\operatorname{int}(B_\pm)$ and $U_0=U_-\cap U_+$.
The index subposet at each point of $U$ has an initial object.
The inclusions $\operatorname{int}(B_0)\hookrightarrow U_0$ and $U\hookrightarrow\operatorname{int}(D)$ induce equivalences on $\Exit$.
Indeed, clamping $\operatorname{int}(B_-)\cap\operatorname{int}(B_+)$ onto the box
\[
  \Bigl[-\bigl(M-\tfrac52\bigr),M-\tfrac52\Bigr]^i\times\Bigl[c-\tfrac\varepsilon8,c+\tfrac\varepsilon8\Bigr]\times\Bigl[-\bigl(M-\tfrac52\bigr),M-\tfrac52\Bigr]^{n-i-1}\subset\operatorname{int}(B_0)
\]
preserves strata since $M-\tfrac52>R_0$ and $Y$ is $x_{i+1}$-invariant on $\{\abs{x_{i+1}-c}<\varepsilon\}$, and clamping $\operatorname{int}(D)$ onto $[-(M-\tfrac32),M-\tfrac32]^n$ preserves strata since $M-\tfrac32>R_0$. Apply \lk{corollary.20.3.6}{Corollary\nobreakspace 20.3.6\null } to both clamps.
By hypothesis $\omega$ is an equivalence at the three nonapex vertices.
Thus \lk{lemma.20.6.7}{Lemma\nobreakspace 20.6.7\null } identifies $\Win(Y)$ with $\Exit(U,Y)^{\op}$ compatibly with $\omega_Y$, which is therefore an equivalence.
\end{proof}

For atoms, we cover a neighbourhood of the boundary of the normal model by boxes, one for each signed face of the cube.
The next two lemmas compute the corresponding boxes of a globe.

\begin{lemma}[Inert maps between globes are signed faces]
\label{lem:exit-inert-globe-faces}
Let $n\geq0$, and for $0\leq i\leq n$ write $C_i=(\walkingid^{n-i})^*c_i\in\Mol_n$.
\begin{enumerate}[label=\textup{(\roman*)}]
  \item\ilb{item:exit-inert-globe-faces-maps}
    For $0\leq i,j\leq n$, the space of inert maps $C_i\inertto C_j$ in $\Mol_n^+$ is discrete.
    It is $\{\sigma_i^-,\sigma_i^+\}$ if $i<j$, it is $\{\id_{C_i}\}$ if $i=j$, and it is empty if $i>j$.
  \item\ilb{item:exit-inert-globe-faces-slice}
    The full subcategory of $((\Mol_n^+)^{\Inert})_{/c_n}$ on the arrows with source some $C_i$ is the poset $\Face_n^{\triangleright}$, where $(i,\epsilon)\in\Face_n$ corresponds to $\sigma_i^\epsilon\colon C_i\inertto c_n$ and the terminal vertex to $\id_{c_n}$ (\lk{notation.1.1.26}{Notation\nobreakspace 1.1.26\null }).
\end{enumerate}
\end{lemma}
\begin{proof}[prf:exit-inert-globe-faces]
\emph{Assertion~\lk{section*.2502}{\textup{{\textup  {(i)}}\null }}.}
By \lk{section*.776}{Proposition\nobreakspace 7.3.15\null \nobreakspace\textup{{\textup  {(iii)}}\null }}, \lk{lemma.5.3.15}{Lemma\nobreakspace 5.3.15\null }, and \lk{section*.3078}{Theorem\nobreakspace A.3.8\null \nobreakspace\textup{{\textup  {(ii)}}\null }}, realization identifies the maps $C_i\to C_j$ in $\Mol_n^+$ with the strict functors $c_i\to c_j$, and the inert maps with the inert functors.
A strict functor $c_i\to c_j$ is an $i$-cell of $c_j$ (\lk{notation.1.1.10}{Notation\nobreakspace 1.1.10\null }).
The $i$-cells of $c_j$ are the cells $\sigma_i^-$ and $\sigma_i^+$ for $i<j$, the cell $\id_{c_i}$ for $i=j$, and identity cells $v\walkingid$ with $v\colon c_{i-1}\to c_j$.
The first two kinds are inert (\lk{lemma.2.1.9}{Lemma\nobreakspace 2.1.9\null }, \lk{theorem.2.6.2}{Theorem\nobreakspace 2.6.2\null }).
Suppose that an identity cell $v\walkingid$ is inert.
It is then right orthogonal to $\walkingid\colon c_i\to c_{i-1}$ (\lk{definition.1.2.11}{Definition\nobreakspace 1.2.11\null }), so the square with top arrow $\id_{c_i}$ and bottom arrow $v$ has a lift $l\colon c_{i-1}\to c_i$ with $l\walkingid=\id_{c_i}$.
This is impossible, because the top cell of $c_i$ is not an identity.

\emph{Assertion~\lk{section*.2503}{\textup{{\textup  {(ii)}}\null }}.}
By~\lk{section*.2502}{\textup{{\textup  {(i)}}\null }}, the objects are the arrows $\sigma_i^\epsilon$ for $(i,\epsilon)\in\Face_n$ and $\id_{c_n}$, and all mapping spaces are discrete.
By~\lk{section*.2502}{\textup{{\textup  {(i)}}\null }} and the globular identities $\sigma_j^\delta\sigma_i^\epsilon=\sigma_i^\epsilon$ (\lk{notation.1.1.26}{Notation\nobreakspace 1.1.26\null }), there is exactly one map from $\sigma_i^\epsilon$ to $\sigma_j^\delta$ over $c_n$ if $(i,\epsilon)\leq(j,\delta)$, and none otherwise.
\end{proof}

\begin{lemma}[Signed boxes realize the faces of a globe]
\label{lem:exit-globe-box-occurrence}
Let $n\geq1$, let $(S,\epsilon)\in\cF_n$ (\lk{notation.13.6.1}{Notation\nobreakspace 13.6.1\null }), and let $0<p<q$ and $w>0$.
Let $K\subseteq\R^n$ be the box whose $j$-th interval is $\epsilon_j[p,q]$, the image of $[p,q]$ under multiplication by the sign $\epsilon_j$, if $j\in S$, and $[-w,w]$ if $j\notin S$.
Put $X=\GlobeR{n}{n}$ (\lk{definition.13.7.3}{Definition\nobreakspace 13.7.3\null }), $i=\min S-1$, and $\sigma=\epsilon_{\min S}$.
Then $K$ is collared in $X$, and the equivalence $\mol\colon\PastR[+]{n}\xrightarrow{\simeq}\Mol_n^+$ carries the box zoom $\BZoom_{X,K}\colon X_K\inertto X$ (\lk{definition.17.4.2}{Definition\nobreakspace 17.4.2\null }) to the signed face $\sigma_i^\sigma\colon(\walkingid^{n-i})^*c_i\inertto c_n$, up to equivalence over $c_n$.
\end{lemma}
\begin{proof}[prf:exit-globe-box-occurrence]
The stratum of $X$ containing a point is determined by the index and the sign of its first nonzero coordinate.

\emph{Step~1: the boxes that occur in $X$ are globes.}
On a sufficiently thin collar of a face $(J,\zeta)$ of $K$, each coordinate $x_j$ with $j\in J$ has a fixed nonzero sign, so $X$ is invariant under translation in $x_j$ there.
Hence $K$ is collared in $X$ (\lk{definition.17.1.6}{Definition\nobreakspace 17.1.6\null }).

Let $B$ be a box collared in $X$.
We claim the following.
\begin{enumerate}[label=\textup{(\arabic*)}]
  \item If the first $i$ intervals of $B$ contain $0$ in their interiors and $\sigma x_{i+1}>0$ on $B$, then $X_B=\GlobeR{i}{n}$.
  \item If all intervals of $B$ contain $0$ in their interiors, then $X_B=X$.
\end{enumerate}
In the first case, the members of $X\|_B$ in $\operatorname{int}(B)$ record the index and sign of the first nonzero coordinate among $x_1,\ldots,x_i$, with one further member on which these coordinates vanish.
In the second case, they record the first nonzero coordinate among all coordinates.
In both cases the members are convex.
Outward continuation pulls $X\|_B$ back along a product of increasing maps of $\R$ onto the open intervals of $B$, and for a sufficiently small collar width these maps fix $0$ whenever it lies in the interior of the interval (\lk{construction.17.1.12}{Construction\nobreakspace 17.1.12\null }, \lk{construction.13.8.12}{Construction\nobreakspace 13.8.12\null }, \lk{section*.2068}{Lemma\nobreakspace 17.1.13\null \nobreakspace\textup{{\textup  {(i)}}\null }}).
So the same sign tests describe $X_B=\operatorname{ext}(X\|_B)$ on $\R^n$.

\emph{Step~2: a cut between the origin and $K$.}
Choose $0<u<p$ and $0<\eta<\min\{u,p-u\}$, and put $c=\sigma u$.
On the slab $\{\abs{x_{i+1}-c}<\eta\}$ the coordinate $x_{i+1}$ has the sign $\sigma$, so $(c,\eta)$ is a strong transverse cut of $X$ in direction $x_{i+1}$ (\lk{definition.19.8.1}{Definition\nobreakspace 19.8.1\null }).
The number $u$ is an end radius of $X$ (\lk{section*.1521}{Proposition\nobreakspace 13.7.4\null \nobreakspace\textup{{\textup  {(i)}}\null }}).
Take the boxes $B_0\boxin B_\pm\boxin D$ of this cut with $M>3+\max\{u+\eta,q,w\}$ (\lk{construction.19.8.2}{Construction\nobreakspace 19.8.2\null }).
They are collared in $X$ (\lk{lemma.19.8.3}{Lemma\nobreakspace 19.8.3\null }).
The $(i+1)$-st interval of $B_\sigma$ is $\sigma[u-\tfrac\eta2,M-1]$ and its other intervals are $[-(M-1),M-1]$, so $K\boxin B_\sigma$.
By Step~1,
\[
  X_K=X_{B_0}=X_{B_\sigma}=\GlobeR{i}{n},
  \qquad
  X_{B_{-\sigma}}=X.
\]

\emph{Step~3: the zoom into the half of the cut that contains $K$.}
Put $C_i=(\walkingid^{n-i})^*c_i$.
By \lk{proposition.16.1.12}{Proposition\nobreakspace 16.1.12\null }, $\mol$ carries the cut cocone of $(X,c,\eta)$ (\lk{definition.19.8.5}{Definition\nobreakspace 19.8.5\null }) to a commutative square of inert maps
\[
  \dg{191}{61.4693pt}{24.65266pt}{24.65266pt}
\]
with upper right vertex $\mol X_{B_{-\sigma}}$ and lower left vertex $\mol X_{B_\sigma}$.
The vertical arrows are equivalences by \lk{section*.2502}{Lemma\nobreakspace 20.6.9\null \nobreakspace\textup{{\textup  {(i)}}\null }}.
By \lk{section*.2402}{Lemma\nobreakspace 19.8.9\null \nobreakspace\textup{{\textup  {(i)}}\null }}, the top arrow includes the $i$-target of the lower factor if $\sigma=+$ and the $i$-source of the upper factor if $\sigma=-$, so it is $\sigma_i^\sigma$ in both cases.
Hence the bottom arrow, the image of $\BZoom_{X,B_\sigma}$, is equivalent to $\sigma_i^\sigma$ over $c_n$.
By \lk{section*.2209}{Proposition\nobreakspace 17.4.3\null \nobreakspace\textup{{\textup  {(ii)}}\null }}, $\BZoom_{X,K}\simeq\BZoom_{X,B_\sigma}\circ\BZoom_{X_{B_\sigma},K}$.
The second factor maps to an inert map $C_i\inertto C_i$, which is an equivalence by \lk{section*.2502}{Lemma\nobreakspace 20.6.9\null \nobreakspace\textup{{\textup  {(i)}}\null }}.
\end{proof}

\begin{proposition}[The comparison is an equivalence on atoms]
\label{prop:exit-exit-atoms}
Let $n\geq1$, and suppose that $\omega_X\colon\Win(X)\to\Exit_n^{\op}(X)$ (\lk{proposition.20.6.2}{Proposition\nobreakspace 20.6.2\null }) is an equivalence for every $X\in\PastR{n}_0$ whose molecule $\mol X$ is an identity $\walkingid^*P_0$ ($P_0\in\Mol_{n-1}$).
Then $\omega_Y$ is an equivalence for every $Y\in\PastR{n}_0$ whose molecule $\mol Y$ is an $n$-atom.
\end{proposition}
\begin{proof}[prf:exit-exit-atoms]
\emph{Step~1: a normal family that represents the mark.}
Put $A=\mol Y$, and write $a\colon c_n\actto A$ for its mark, the unique arrow from the marked globe to $A$ in $\Mol_n$ (\lk{definition.3.1.1}{Definition\nobreakspace 3.1.1\null }).
By \lk{theorem.15.4.2}{Theorem\nobreakspace 15.4.2\null } and \lk{corollary.13.9.4}{Corollary\nobreakspace 13.9.4\null }, $a$ is represented by a vertex $h\in\Norm_{n,1,0}$.
Put $G'=d_1h$ and $E=d_0h$, so that $\operatorname{int}(G')$ realizes $c_n$ and $\operatorname{int}(E)$ realizes $A$.
Let $G_n$ be the normal model of the geometric globe $X=\GlobeR{n}{n}$ (\lk{theorem.13.8.11}{Theorem\nobreakspace 13.8.11\null }).
By \lk{proposition.16.1.12}{Proposition\nobreakspace 16.1.12\null }, $G'$ and $G_n$ lie in the same component of $\Norm_{n,0}$.
Choose a finite chain of edges of $\Norm_{n,0}$, traversed in either direction, from $G'$ to $G_n$.

By \lk{section*.2434}{Theorem\nobreakspace 20.2.5\null \nobreakspace\textup{{\textup  {(i)}}\null }} with $k=n$, the $n$-atom $A$ is realized by a geometric $n$-atom, and $\operatorname{int}(E)$ lies in the path component of this geometric atom (\lk{theorem.15.4.2}{Theorem\nobreakspace 15.4.2\null }).
So $\operatorname{int}(E)$ is $n$-atomic (\lk{definition.20.2.2}{Definition\nobreakspace 20.2.2\null }).
It is itself a geometric $n$-atom, because the normal models of geometric atoms form a union of components of $\Norm_{n,0}$ (\lk{definition.14.7.3}{Definition\nobreakspace 14.7.3\null }, \lk{section*.1794}{Proposition\nobreakspace 14.7.21\null \nobreakspace\textup{{\textup  {(i)}}\null }}).
By \lk{corollary.15.1.39}{Corollary\nobreakspace 15.1.39\null }, \lk{definition.15.1.11}{Definition\nobreakspace 15.1.11\null }, and \lk{lemma.15.1.38}{Lemma\nobreakspace 15.1.38\null }, there is a face-preserving stratified PL homeomorphism
\[
  \phi\colon\overline\Cone_{D^n}\bigl(\Ang(\partial E)\bigr)\xrightarrow{\;\cong\;}E.
\]

Put $V=\mathring D^n$, $o=\phi(0)$, and $V^*=V\setminus\{o\}$, and for $0<t<1$ put $U_t=\{x\in V:r(x)>t\}$, where $r(x)=\max_j\abs{x_j}$.
Choose $0<b<R<1$ with $r(o)<R$ such that $1-b$ is smaller than a collar width of $h$, of $G_n$, and of each of the chosen edges (\lk{definition.13.8.7}{Definition\nobreakspace 13.8.7\null }).
Let $F$ be one of these families or one of their faces.
Over each point of its base, $F$ is invariant under translation in $x_j$ on each of the two strips $\{x\in V:b<\pm x_j<1\}$, for every $1\leq j\leq n$ (\lk{definition.13.8.6}{Definition\nobreakspace 13.8.6\null }).
Moving one coordinate at a time, we see that a segment in $V$ lies in a single stratum of $F$ if each coordinate is constant along it or stays in one of the intervals $(b,1)$ and $(-1,-b)$.
We call this property the \emph{strip invariance} of $F$.

\emph{Step~2: removing the vertex of the atom.}
Compression identifies $(\R^n,\operatorname{int}(E))$ with $(V,E)$ (\lk{definition.13.8.4}{Definition\nobreakspace 13.8.4\null }), so $o$ is a terminal object of $\Exit(V,E)^{\op}$, and $\{o\}$ is the only $0$-dimensional stratum of $E$ in $V$ (\lk{lemma.20.6.1}{Lemma\nobreakspace 20.6.1\null }).
An exit simplex of $V$ with all vertices in $V^*$ stays in $V^*$, and no exit edge leads from $V^*$ to $o$ (\lk{definition.20.3.1}{Definition\nobreakspace 20.3.1\null }).
Hence $\Exit(V^*,E)^{\op}$ is the full subcategory of $\Exit(V,E)^{\op}$ on the objects that are not terminal, and no arrow leads from a terminal object to it.

We claim that the inclusion $U_R\to V^*$ induces an equivalence on exit categories.
Since $\phi$ preserves the boundary, the set $\phi^{-1}(\{r\leq R\})$ is compact in $V$, and so is $\phi(\{r\leq u\})$ for $u<1$.
Choose $0<u<1$ above the largest radius on the first set, and then $R<t<1$ above the largest radius on the second.
Then
\[
  U_t\;\subseteq\;\phi(U_u)\;\subseteq\;U_R\;\subseteq\;V^*.
\]
\begin{enumerate}[label=\textup{(\arabic*)}]
  \item The inclusion $\phi(U_u)\to V^*$ is a homotopy equivalence over $[n]$.
  Indeed, before we apply $\phi$, both spaces retract along the rays from $0$ onto the sphere of radius $\tfrac12(1+u)$, and every open ray lies in a single stratum (\lk{construction.14.7.1}{Construction\nobreakspace 14.7.1\null }).
  \item The inclusion $U_t\to U_R$ is a homotopy equivalence over $[n]$.
  Let $g$ be the odd increasing PL homeomorphism of $(-1,1)$ that fixes $[0,b]$ and maps $[b,R]$ and $[R,1)$ affinely onto $[b,t]$ and $[t,1)$.
  Then $g^n$ maps $U_R$ onto $U_t$.
  Linear interpolation between $g^n$ and the identity does not decrease absolute values, so it preserves both $U_R$ and $U_t$.
  Every coordinate that moves stays in one strip, so by strip invariance the interpolation preserves strata.
\end{enumerate}
All these spaces are open in $(V,E)$, hence conically stratified by dimension (\lk{lemma.20.3.4}{Lemma\nobreakspace 20.3.4\null }).
By \lk{lemma.20.3.5}{Lemma\nobreakspace 20.3.5\null }, both inclusions induce equivalences on exit categories, and the claim follows by two-out-of-six.

\emph{Step~3: a cover of $U_R$ by one box for each signed face.}
Let $I=\cF_n^{\op}$ (\lk{notation.13.6.1}{Notation\nobreakspace 13.6.1\null }), and choose numbers
\[
  R<p_1<\cdots<p_n<q_n<\cdots<q_1<w_n<\cdots<w_1<1.
\]
For $\xi=(S,\epsilon)\in I$ with $s=\abs{S}$, put
\[
  U_\xi=\{x\in V:\epsilon_jx_j>R\text{ for all }j\in S\},
\]
and let $K_\xi$ be the box whose $j$-th interval is $\epsilon_j[p_s,q_s]$ if $j\in S$ and $[-w_s,w_s]$ if $j\notin S$.
For the terminal vertex $\infty$ of $I^{\triangleright}$, put $K_\infty=D^n$.
These sets have the following properties.
\begin{enumerate}[label=\textup{(\arabic*)}]
  \item For $\xi<\xi'$ in $I$, we have $U_\xi\subseteq U_{\xi'}$ and $K_\xi\boxin K_{\xi'}\boxin K_\infty$.
  Indeed, the signed set shrinks from $\xi$ to $\xi'$, so the numbers $p_s$ decrease and the numbers $q_s$ and $w_s$ increase, and an interval that is no longer signed lies inside the new interval $[-w_{s'},w_{s'}]$ because $q_1<w_n$.
  \item For every $x\in U_R$, the poset $\{\xi\in I:x\in U_\xi\}$ has an initial object, namely the nonempty set of all $j$ with $\abs{x_j}>R$ with the signs of the $x_j$.
  \item For every $\xi\in I$, the inclusion $\operatorname{int}(K_\xi)\to U_\xi$ induces an equivalence on exit categories.
  To see this, let $g_\xi\colon U_\xi\to\operatorname{int}(K_\xi)$ be the product of the increasing affine maps of $\epsilon_j(R,1)$ onto $\epsilon_j(p_s,q_s)$ for $j\in S$ and of the odd increasing maps of $(-1,1)$ onto $(-w_s,w_s)$ that fix $[0,b]$ and are affine on $[b,1)$ for $j\notin S$.
  Linear interpolation between $g_\xi$ and the identity stays in $U_\xi$ and, on $\operatorname{int}(K_\xi)$, in $\operatorname{int}(K_\xi)$ by convexity.
  It preserves strata by strip invariance, so \lk{lemma.20.3.5}{Lemma\nobreakspace 20.3.5\null } applies.
\end{enumerate}

\emph{Step~4: the box cocones $D_0$ and $D_1$.}
Let $F$ be $h$, $G_n$, one of the chosen edges, or a face of one of these.
Every endpoint of an interval of $K_\xi$, for $\xi\in I$, has absolute value strictly between $R$ and~$1$.
So there is a width $\eta>0$ such that, on the collar of width $\eta$ of a face $(J,\zeta)$ of $K_\xi$, every coordinate $x_j$ with $j\in J$ stays in one strip, and such that $K_\xi^{+\eta}\subseteq\operatorname{int}(K_{\xi'})$ for all $\xi<\xi'$ in $I^{\triangleright}$.
By strip invariance, each $K_\xi$ is collared in $F$ with width $\eta$, over the whole base of $F$ (\lk{definition.17.1.6}{Definition\nobreakspace 17.1.6\null }).
Hence
\[
  (\xi_0<\cdots<\xi_m)\longmapsto\bigl((K_{\xi_0}\boxin\cdots\boxin K_{\xi_m}),\,F\|_{K_{\xi_m}}\bigr)
\]
assigns to each chain of $I^{\triangleright}$ a simplex of a nested-box complex (\lk{lemma.17.1.10}{Lemma\nobreakspace 17.1.10\null }, \lk{section*.2088}{Lemma\nobreakspace 17.1.29\null \nobreakspace\textup{{\textup  {(i)}}\null }}).
This assignment is semi-simplicial, because the face map that deletes the last box restricts the family to the box before it, and the other face maps forget a box.

For $F=G'$ and $F=E$ we obtain strict box chains on $I^{\triangleright}$.
Let $D_0$ and $D_1$ be their box-chain functors (\lk{definition.20.4.16}{Definition\nobreakspace 20.4.16\null }), and put $Z=D_1(\infty)$, so that $Z\simeq\operatorname{int}(E)\simeq Y$ (\lk{corollary.17.3.22}{Corollary\nobreakspace 17.3.22\null }, \lk{theorem.19.7.2}{Theorem\nobreakspace 19.7.2\null }).
The chosen edges give homotopies of semi-simplicial maps, so $D_0$ is equivalent to the box-chain functor of $G_n$ (\lk{lemma.20.4.14}{Lemma\nobreakspace 20.4.14\null }).

For $F=h$ the simplices lie in $(\sNest_{1,m})_0$.
By $\Xi_n$ (\lk{theorem.17.3.20}{Theorem\nobreakspace 17.3.20\null }) and the rectangles of \lk{construction.7.1.44}{Construction\nobreakspace 7.1.44\null }, they give diagrams $[1]\times[m]\to\Catn{n}$, compatibly with the face maps.
By \lk{lemma.20.4.14}{Lemma\nobreakspace 20.4.14\null }, applied to the nerve of $\Fun([1],\Catn{n})$, these diagrams assemble to a natural transformation
\begin{equation}\label{eq:exit-atom-cocone-transformation}
  \rho_n\mol D_0\longrightarrow\rho_n\mol D_1
  \qquad\text{in }\Fun\bigl(N(I^{\triangleright}),\Catn{n}\bigr)
\end{equation}
between cocones of inert functors (\lk{construction.19.7.1}{Construction\nobreakspace 19.7.1\null }, \lk{definition.17.3.21}{Definition\nobreakspace 17.3.21\null }).
Its components are active and underlie maps of $\Mol_n$.
Its component at $\infty$ is $a\colon c_n\actto A$, because outward continuation is homotopic to the interior isomorphism on the fixed cube (\lk{corollary.17.3.22}{Corollary\nobreakspace 17.3.22\null }, \lk{lemma.17.1.42}{Lemma\nobreakspace 17.1.42\null }).

\emph{Step~5: $\mol D_0$ is the face cocone of the globe.}
Let $\operatorname{lead}_n\colon I\to\Face_n$ be the map $(S,\epsilon)\mapsto(\min S-1,\epsilon_{\min S})$ of \lk{lemma.14.5.4}{Lemma\nobreakspace 14.5.4\null }.
We show that $\mol D_0$ is the composite of $\operatorname{lead}_n^{\triangleright}$ with the cocone of the signed faces $\sigma_i^\sigma\colon(\walkingid^{n-i})^*c_i\inertto c_n$ over $\Face_n^{\triangleright}$.
By \lk{section*.2503}{Lemma\nobreakspace 20.6.9\null \nobreakspace\textup{{\textup  {(ii)}}\null }}, it suffices to show that $\mol D_0$ carries the arrow $\xi\to\infty$ to $\sigma_i^\sigma$, where $(i,\sigma)=\operatorname{lead}_n(\xi)$.

By Step~4, we may compute with the box chain of $G_n$; the two apexes are identified with $c_n$ in only one way (\lk{section*.2502}{Lemma\nobreakspace 20.6.9\null \nobreakspace\textup{{\textup  {(i)}}\null }}).
Compression and outward continuation preserve zero and the sign in each coordinate (\lk{notation.13.6.7}{Notation\nobreakspace 13.6.7\null }, \lk{construction.13.8.12}{Construction\nobreakspace 13.8.12\null }), and these determine the strata of $X$.
Hence $X=\operatorname{ext}(G_n)$ and $X\|_{D^n}=G_n$.
Since $X$ has an end radius smaller than~$1$ (\lk{section*.1521}{Proposition\nobreakspace 13.7.4\null \nobreakspace\textup{{\textup  {(i)}}\null }}), the arrow represented by $((K_\xi\boxin D^n),G_n)$ is the box zoom $\BZoom_{X,K_\xi}$ (\lk{definition.17.4.2}{Definition\nobreakspace 17.4.2\null }).
By \lk{lemma.20.6.10}{Lemma\nobreakspace 20.6.10\null }, $\mol$ carries it to $\sigma_i^\sigma$.

\emph{Step~6: $\mol D_1$ is the face cocone of the atom.}
Let $\xi\in I$ and $(i,\sigma)=\operatorname{lead}_n(\xi)$, and put $P_\xi=\mol D_1(\xi)$.
The naturality square of \lk{equation.20.3}{Equation\nobreakspace 20.3\null } for $\xi\to\infty$ is a factorization
\[
  c_i\xactto[\lambda_\xi]\rho_nP_\xi\inertto A
\]
of $a\sigma_i^\sigma$, hence a support of $a\sigma_i^\sigma$ (\lk{definition.1.3.1}{Definition\nobreakspace 1.3.1\null }).
The component of \lk{equation.20.3}{Equation\nobreakspace 20.3\null } at $\xi$ underlies a map $(\walkingid^{n-i})^*c_i\to P_\xi$ in $\Mol_n$, so the mark of $P_\xi$ is $\lambda_\xi\walkingid^{n-i}$.
Therefore
\[
  P_\xi\simeq(\walkingid^{n-i})^*\partial_i^\sigma A
\]
(\lk{definition.3.1.10}{Definition\nobreakspace 3.1.10\null }, \lk{lemma.3.1.9}{Lemma\nobreakspace 3.1.9\null }).
In particular, $P_\xi$ is an identity, because $i<n$.
The transformation \lk{equation.20.3}{Equation\nobreakspace 20.3\null } has active components and inert targets over $A$, so it exhibits $\xi\mapsto(P_\xi\inertto A)$ as the diagram of supports of the functors $a\sigma_i^\sigma$, naturally in $\xi$ (\lk{lemma.1.3.3}{Lemma\nobreakspace 1.3.3\null }).

The functors $a\sigma_i^\sigma$, for $(i,\sigma)\in\Face_n$, have the colimit $a|_{\partial c_n}\colon\partial c_n\to A$ in $(\Catn{n})_{/A}$ (\lk{notation.1.1.26}{Notation\nobreakspace 1.1.26\null }).
Since $A$ is free, \lk{lemma.3.1.12}{Lemma\nobreakspace 3.1.12\null } computes the colimit of their supports as a colimit of computads over $\Gen(A)$, and this colimit is the support $\partial A$ of $a|_{\partial c_n}$ (\lk{definition.3.1.10}{Definition\nobreakspace 3.1.10\null }).
The map $\operatorname{lead}_n$ is final (\lk{lemma.14.5.4}{Lemma\nobreakspace 14.5.4\null }), so
\[
  \Bigl(\colim_{\xi\in I}\Gen(P_\xi)\longrightarrow\Gen(A)\Bigr)
  \;\simeq\;
  \bigl(\Gen(\partial A)\longrightarrow\Gen(A)\bigr)
  \qquad\text{in }(\Cpd_n)_{/\Gen(A)},
\]
where $\Gen(\partial A)$ has no $n$-generators.
Write $A\simeq\At(B)$.
The inclusion $B\inertto\At(B)$ exhibits $B$ as the boundary of $A$ and adds exactly one $n$-generator (\lk{theorem.3.3.3}{Theorem\nobreakspace 3.3.3\null }, \lk{definition.3.3.1}{Definition\nobreakspace 3.3.1\null }).
So $\Gen(\partial A)\to\Gen(A)$ is the inclusion of the $(n-1)$-truncation, and $\Gen_n(A)\simeq\ast$.

\emph{Step~7: excision away from the terminal objects.}
For $\xi\in I$, the diagram $D_1(\xi)$ is represented by a compact outward continuation (\lk{section*.2072}{Lemma\nobreakspace 17.1.14\null \nobreakspace\textup{{\textup  {(ii)}}\null }}), and its molecule $P_\xi$ is an identity by Step~6.
So $\omega_{D_1(\xi)}$ is an equivalence by hypothesis.
Step~3 supplies the remaining hypotheses of \lk{lemma.20.6.7}{Lemma\nobreakspace 20.6.7\null } for the box chain of $E$ and the open sets $U_\xi\subseteq U_R$.
With the equivalence $\chi\colon\Exit_n^{\op}(Z)\xrightarrow{\simeq}\Exit(V,E)^{\op}$ of \lk{proposition.20.5.7}{Proposition\nobreakspace 20.5.7\null } at $\infty$, we obtain the commutative square
\[
  \dg{192}{183.47589pt}{26.84717pt}{26.84717pt}
\]
By Step~2, the bottom arrow is fully faithful, its image consists of the objects that are not terminal, and no arrow leads from a terminal object to this image.

The top arrow has the same properties.
Indeed, $\Win(Z)\simeq(\Atom_n)_{/\Gen(A)}$ (\lk{section*.2435}{Theorem\nobreakspace 20.2.5\null \nobreakspace\textup{{\textup  {(ii)}}\null }}).
A map from an atom of dimension less than $n$ to $\Gen(A)$ factors uniquely through the truncation $\Gen(\partial A)$ (\lk{lemma.2.1.7}{Lemma\nobreakspace 2.1.7\null }), so the top arrow is fully faithful, and its image consists of the windows of codimension less than~$n$.
An $n$-atom has no map to a computad without $n$-generators (\lk{notation.2.1.4}{Notation\nobreakspace 2.1.4\null }), so no arrow leads from an $n$-atomic window to this image.
Since $\Gen_n(A)\simeq\ast$, every $n$-atomic window is equivalent to the identity window (\lk{section*.2435}{Theorem\nobreakspace 20.2.5\null \nobreakspace\textup{{\textup  {(ii)}}\null }}), and the identity window is terminal in $\Win(Z)$ because $Z$ is $n$-atomic (\lk{definition.20.2.3}{Definition\nobreakspace 20.2.3\null }).

So $\chi\circ\omega_Z$ restricts to an equivalence between the full subcategories of objects that are not terminal.
It carries the identity window to a terminal object (\lk{proposition.20.6.2}{Proposition\nobreakspace 20.6.2\null }).
In both categories the space of maps into a terminal object is contractible, and there are no maps from a terminal object to the other objects.
Hence $\chi\circ\omega_Z$ is an equivalence, and so is $\omega_Z$.
By naturality along $Z\simeq Y$, $\omega_Y$ is an equivalence.
\end{proof}

\begin{theorem}[The Exit-Path Theorem]
\label{thm:exit-strata-exit}
Let $n\geq0$.
The natural transformation $\omega$ of \lk{proposition.20.6.2}{Proposition\nobreakspace 20.6.2\null } is an equivalence of functors $(\PastR[+]{n})^{\Inert}\to\CatInf$:
\[
  \omega\colon\Win(-)\xrightarrow{\;\simeq\;}\Exit_n^{\op}(-).
\]
\end{theorem}
\begin{proof}[prf:exit-strata-exit]
We claim that for every $n\geq0$ and every $Y\in\PastR{n}_0$, $\omega_Y\colon\Win(Y)\to\Exit_n^{\op}(Y)$ is an equivalence.
By naturality of $\omega$ on $(\PastR[+]{n})^{\Inert}$, the claim depends only on the path component of $Y$ in $\PastR{n}_0\simeq\Mol_n^{\simeq}$ (\lk{theorem.19.7.2}{Theorem\nobreakspace 19.7.2\null }).
We induct on $n\geq0$, and for fixed $n\geq1$ on the generation of $\mol Y$ from identities, binary composites, and $n$-atoms (\lk{theorem.3.3.7}{Theorem\nobreakspace 3.3.7\null }).

For $n=0$, $\PastR[+]{0}\simeq\{\bullet\}$ and $\omega_\bullet\colon\Delta^0\xrightarrow{\simeq}\Delta^0$ is an equivalence.
Fix $n\geq1$ and assume the claim in all dimensions $<n$.
\begin{enumerate}[label=\textup{(\arabic*)}]
  \item \emph{Identities.}
    If $\mol Y\simeq\walkingid^*P_0$ with $P_0\in\Mol_{n-1}$, pick $Y_0\in\PastR{n-1}_0$ with $\mol Y_0\simeq P_0$ (\lk{theorem.15.4.2}{Theorem\nobreakspace 15.4.2\null }); then $Y$ lies in the component of $Y_0\times\R$ (\lk{section*.2039}{Proposition\nobreakspace 16.1.11\null \nobreakspace\textup{{\textup  {(ii)}}\null }}).
    By \lk{section*.2496}{Lemma\nobreakspace 20.6.5\null \nobreakspace\textup{{\textup  {(ii)}}\null }}, $\Exit(\pr_{<n})^{\op}\circ\omega^{(n)}_{Y_0\times\R}\circ(-\times\R)_*\simeq\omega^{(n-1)}_{Y_0}$.
    Since $(-\times\R)_*$, $\Exit(\pr_{<n})^{\op}$, and (by induction) $\omega^{(n-1)}_{Y_0}$ are equivalences, so is $\omega^{(n)}_{Y_0\times\R}$.
  \item \emph{Binary composites.}
    If $\mol Y\simeq Q\circ_iP$ ($0\leq i<n$) along $F=\partial_i^+P\simeq\partial_i^-Q\in\Mol_i$ and $\omega$ is an equivalence on $P$ and $Q$, then $(\walkingid^{n-i})^*F$ is covered by~\textup{(1)} and dimension $i<n$, so $\omega_Y$ is an equivalence by \lk{lemma.20.6.8}{Lemma\nobreakspace 20.6.8\null }.
  \item \emph{Atoms.}
    If $\mol Y$ is an $n$-atom, then $\omega_Y$ is an equivalence by~\textup{(1)} and \lk{proposition.20.6.11}{Proposition\nobreakspace 20.6.11\null }.
\end{enumerate}
This completes the induction on \lk{theorem.3.3.7}{Theorem\nobreakspace 3.3.7\null }.
Since $\PastR{n}_0\xrightarrow{\simeq}\PastR[+]{n}_0$ (\lk{corollary.19.6.4}{Corollary\nobreakspace 19.6.4\null }), $\omega_Y$ is an equivalence for every $Y\in(\PastR[+]{n})^{\Inert}$.
\end{proof}

\begin{corollary}[Strata are generators]
\label{cor:exit-strata-generators}
Let $n\geq0$ and $0\leq k\leq n$.
Passing to codimension-$k$ maximal subgroupoids in \lk{theorem.20.6.12}{Theorem\nobreakspace 20.6.12\null } induces an equivalence of left fibrations over $(\PastR[+]{n})^{\Inert}\simeq(\Mol_n^+)^{\Inert}$ (\lk{definition.20.6.6}{Definition\nobreakspace 20.6.6\null })
\[
  \textstyle\int\Str_k\xrightarrow{\;\simeq\;}\int\Gen_k.
\]
This equivalence is natural in zooms.
Its restriction along $\mol\colon\PastR{n}_0\xrightarrow{\simeq}\Mol_n^{\simeq}$ (\lk{theorem.15.4.2}{Theorem\nobreakspace 15.4.2\null }) identifies the codimension-$k$ stratum bundle with the $k$-generator bundle.
\end{corollary}
\begin{proof}[prf:exit-strata-generators]
Taking maximal subgroupoids in \lk{theorem.20.6.12}{Theorem\nobreakspace 20.6.12\null } and combining \lk{section*.2435}{Theorem\nobreakspace 20.2.5\null \nobreakspace\textup{{\textup  {(ii)}}\null }} with \lk{section*.2488}{Corollary\nobreakspace 20.5.6\null \nobreakspace\textup{{\textup  {(i)}}\null }} yields a natural equivalence in $\Fun((\PastR[+]{n})^{\Inert},\Spa)$:
\[
  \coprod_{k=0}^n\Gen_k(\mol(-))
  \;\simeq\;
  \coprod_{k=0}^n\Win_k(-)^{\simeq}
  \;\xrightarrow[\;\simeq\;]{\;\omega^{\simeq}\;}\;
  \coprod_{k=0}^n\Sing\bigl(\Str_k(-)\bigr).
\]
Because $\omega$ preserves codimension~$k$ (\lk{proposition.20.6.2}{Proposition\nobreakspace 20.6.2\null }), $\omega^{\simeq}$ restricts on each summand to an equivalence $\Gen_k(\mol(-))\xrightarrow{\simeq}\Sing(\Str_k(-))$ natural in zooms.
Unstraightening (dual of \lk{proposition.A.1.2}{Proposition\nobreakspace A.1.2\null }, \lk{definition.20.6.6}{Definition\nobreakspace 20.6.6\null }) yields an equivalence of left fibrations $\int\Str_k\xrightarrow{\simeq}\int\Gen_k$ over $(\PastR[+]{n})^{\Inert}\simeq(\Mol_n^+)^{\Inert}$, which pulls back along $\mol\colon\PastR{n}_0\xrightarrow{\simeq}\Mol_n^{\simeq}$ to the asserted equivalence of bundles.
\end{proof}

\begin{remark}[Exit paths in the literature]
\label{rem:exit-exit-literature}
For a conically smooth stratified space $X$, Ayala, Francis, and Tanaka state an equivalence between the enter-path category of basic charts and $\Exit(X)^{\op}$ \cite[{Corollary~1.2.10}]{AFT17}.
Ayala, Francis, and Rozenblyum formulate an absolute exit-path construction over their proposed category of constructible bundles \cite[{Definition~6.4.1}]{AFR18b}.
The PL comparison of \lk{theorem.20.6.12}{Theorem\nobreakspace 20.6.12\null } has the following features.
\begin{enumerate}[label=\textup{(\arabic*)}]
  \item\ilb{item:exit-exit-literature-algebraic-computation-windows} Windows are computed algebraically: $\Win(Y)\simeq(\Atom_n)_{/\Gen(\mol Y)}$ (\lk{theorem.20.2.5}{Theorem\nobreakspace 20.2.5\null }).
  \item\ilb{item:exit-exit-literature-naturality-along-inert-geometric-maps} The comparison is natural under inert maps of escaping pasting diagrams, via the exit-section fibration of \lk{construction.20.4.2}{Construction\nobreakspace 20.4.2\null }.
  \item\ilb{item:exit-exit-literature-generator-spaces-need-not-be-discrete} The generator spaces $\Gen_k(\mol Y)\simeq\Str_k(Y)$ are in general not discrete (\lk{example.3.6.3}{Example\nobreakspace 3.6.3\null }).
\end{enumerate}
\end{remark}

\section{Consequences: strata, grids, descent, and constructible sheaves}\label{sec:exit-consequences}

We record six consequences of the Exit-Path Theorem: codimension-$0$ strata as maps from the zero-globe (\lk{corollary.20.7.1}{Corollary\nobreakspace 20.7.1\null }), the geometric characterization of $1$-discrete molecules (\lk{corollary.20.7.2}{Corollary\nobreakspace 20.7.2\null }), exit posets of grid diagrams (\lk{proposition.20.7.5}{Proposition\nobreakspace 20.7.5\null }), equivalence of computad and exit-path colimits (\lk{corollary.20.7.6}{Corollary\nobreakspace 20.7.6\null }), geometric open-cover descent (\lk{corollary.20.7.7}{Corollary\nobreakspace 20.7.7\null }), and the classification of constructible sheaves by slice computads (\lk{corollary.20.7.8}{Corollary\nobreakspace 20.7.8\null }).

\begin{corollary}[Points of codimension zero are maps from the zero-globe]
\label{cor:exit-zero-windows}
Let $n\geq0$ and let $Y\in\PastR{n}_0$.
Then there are natural equivalences of spaces
\[
  \Gen_0(\mol Y)\;\simeq\;\Win_0(Y)^{\simeq}\;\simeq\;\Map_{\PastR[+]{n}}\bigl(\GlobeR{0}{n},Y\bigr)\;\simeq\;\Sing\bigl(\Str_0(Y)\bigr).
\]
\end{corollary}
\begin{proof}[prf:exit-zero-windows]
At $k=0$, $\GlobeR{0}{n}$ is the unique $0$-atom up to equivalence (\lk{proposition.16.1.12}{Proposition\nobreakspace 16.1.12\null }) with $\Aut_{\Mol_n}((\walkingid^n)^*c_0)\simeq\ast$ (\lk{section*.278}{Theorem\nobreakspace 3.2.3\null \nobreakspace\textup{{\textup  {(iv)}}\null }}, \lk{lemma.3.1.18}{Lemma\nobreakspace 3.1.18\null }), and every morphism out of $(\walkingid^n)^*c_0$ in $\Mol_n^+$ is inert.
Indeed, the active factor of such a morphism lies in the cosieve $\{(\walkingid^n)^*c_0\}$.
Hence \lk{section*.2435}{Theorem\nobreakspace 20.2.5\null \nobreakspace\textup{{\textup  {(ii)}}\null }} and \lk{corollary.20.6.13}{Corollary\nobreakspace 20.6.13\null } yield the displayed equivalences.
\end{proof}

\begin{corollary}[One-discrete molecules have contractible positive-codimension strata]
\label{cor:exit-one-discrete-strata}
Let $n\geq0$ and let $Y\in\PastR{n}_0$.
The following conditions are equivalent:
\begin{enumerate}[label=\textup{(\roman*)}]
  \item\ilb{item:exit-one-discrete-strata-discreteness-associated-molecule} $\mol Y$ is $1$-discrete (\lk{definition.2.6.5}{Definition\nobreakspace 2.6.5\null });
  \item\ilb{item:exit-one-discrete-strata-discreteness-positive-codimension-window-groupoids} for every $1\leq k\leq n-2$, $\Win_k(Y)^{\simeq}$ is homotopy discrete;
  \item\ilb{item:exit-one-discrete-strata-contractibility-relevant-stratum-components} for every $1\leq k\leq n-2$, every connected component of $\Str_k(Y)$ is contractible.
\end{enumerate}
\end{corollary}
\begin{proof}[prf:exit-one-discrete-strata]
For $n=0$, all three conditions are vacuous (\lk{definition.2.6.5}{Definition\nobreakspace 2.6.5\null }).
Assume $n\geq1$.
By \lk{section*.321}{Theorem\nobreakspace 3.4.7\null \nobreakspace\textup{{\textup  {(i)}}\null }}, $\Gen_{n-1}(\mol Y)$ and $\Gen_n(\mol Y)$ are finite discrete, so $1$-discreteness of $\mol Y$ (\lk{definition.2.6.5}{Definition\nobreakspace 2.6.5\null }) is equivalent to homotopy discreteness of $\Gen_k(\mol Y)$ for all $1\leq k\leq n-2$.
Thus~\lk{section*.2513}{\textup{{\textup  {(i)}}\null }}$\;\Leftrightarrow\;$\lk{section*.2514}{\textup{{\textup  {(ii)}}\null }} follows from \lk{section*.2435}{Theorem\nobreakspace 20.2.5\null \nobreakspace\textup{{\textup  {(ii)}}\null }}.
By \lk{corollary.20.6.13}{Corollary\nobreakspace 20.6.13\null }, $\Win_k(Y)^{\simeq}\simeq\Sing(\Str_k(Y))$ for every $1\leq k\leq n-2$.
For every $1\leq k\leq n-2$, each connected component of $\Str_k(Y)$ is a PL manifold (\lk{section*.2053}{Proposition\nobreakspace 16.4.1\null \nobreakspace\textup{{\textup  {(i)}}\null }}) and hence admits a locally finite triangulation (\lk{definition.11.1.6}{Definition\nobreakspace 11.1.6\null }).
Each component is therefore a CW complex, so Whitehead's theorem identifies its weak contractibility with contractibility.
This gives~\lk{section*.2514}{\textup{{\textup  {(ii)}}\null }}$\;\Leftrightarrow\;$\lk{section*.2515}{\textup{{\textup  {(iii)}}\null }}.
\end{proof}

\begin{remark}[One-discrete molecules and one-step Segalification]
\label{rem:exit-one-discrete-necklaces}
Let $n\geq0$ and let $Y\in\PastR{n}_0$.
By \lk{section*.1117}{Theorem\nobreakspace 8.9.8\null \nobreakspace\textup{{\textup  {(i)}}\null }}, the equivalent conditions of \lk{corollary.20.7.2}{Corollary\nobreakspace 20.7.2\null } hold if and only if the one-step necklace functor $\NecOp$ computes Segalification at $\mol Y$.
\end{remark}

\begin{lemma}[Objects of $\Theta_n$ have discrete generators and a face poset of cells]
\label{lem:exit-theta-generators}
Let $n\geq0$ and let $T\in\Theta_n$.
For every $0\leq k\leq n$, $\Gen_k(T)$ is a finite discrete set, every $k$-generator of $T$ has supporting $k$-atom $c_k$, and $(\Atom_n)_{/\Gen(T)}$ is equivalent to the finite poset of generating cells of $T$ ordered by the face relation.
\end{lemma}
\begin{proof}[prf:exit-theta-generators]
We prove by induction on $n\geq0$ that every $T\in\Theta_n$ satisfies the following conditions:
\begin{enumerate}[label=\textup{(\arabic*)}]
  \item $\Gen_k(T)$ is finite discrete for all $0\leq k\leq n$;
  \item every $k$-generator of $T$ has supporting $k$-atom $c_k$;
  \item for every $k$-generator $e\in\Gen_k(T)$ with inert support $u_e\colon c_k\inertto T$ and every $0\leq j<k$, the face inclusions $\sigma_j^-,\sigma_j^+\colon c_j\inertto c_k$ satisfy $u_e\circ\sigma_j^-\neq u_e\circ\sigma_j^+$ in $\Gen_j(T)$.
\end{enumerate}
For $n=0$, $T=c_0$ satisfies~\textup{(1)}--\textup{(3)}.
For $n\geq1$, write $T=[m](T_1,\ldots,T_m)$ with $T_1,\ldots,T_m\in\Theta_{n-1}$.
If $m=0$, then $T=(\walkingid^n)^*c_0$ has one $0$-generator and no generators of positive dimension, and~\textup{(1)}--\textup{(3)} hold.
Suppose that $m\geq1$.
Then $T\simeq\Sigma(T_m)\circ_0\cdots\circ_0\Sigma(T_1)$ (\lk{section*.483}{Lemma\nobreakspace 5.3.8\null \nobreakspace\textup{{\textup  {(i)}}\null }}, \lk{section*.776}{Proposition\nobreakspace 7.3.15\null \nobreakspace\textup{{\textup  {(iii)}}\null }}).
By \lk{section*.277}{Theorem\nobreakspace 3.2.3\null \nobreakspace\textup{{\textup  {(iii)}}\null }}, \lk{lemma.2.1.7}{Lemma\nobreakspace 2.1.7\null }, and \lk{proposition.4.1.10}{Proposition\nobreakspace 4.1.10\null }, $\Gen_0(T)\simeq\{0,1,\ldots,m\}$ and $\Gen_k(T)\simeq\coprod_{r=1}^m\Gen_{k-1}(T_r)$ ($1\leq k\leq n$) are finite discrete by induction, giving~\textup{(1)}.
Every $0$-generator has supporting $0$-atom $c_0$, and every $k$-generator ($k\geq1$) lies in a unique $\Sigma(T_r)$, where \lk{proposition.4.1.11}{Proposition\nobreakspace 4.1.11\null } and induction give supporting $k$-atom $\Sigma(c_{k-1})\simeq c_k$, proving~\textup{(2)}.
For a $k$-generator $e$ in $\Sigma(T_r)$ ($k\geq1$), its $0$-faces are the distinct vertices $r-1\neq r$ of $\Gen_0(T)$, while for $1\leq j<k$ its $j$-faces correspond under $\Sigma$ to distinct $(j-1)$-faces in $T_r$ by induction, proving~\textup{(3)}.

By~\textup{(2)}, every object of $(\Atom_n)_{/\Gen(T)}$ has source $(\walkingid^{n-k})^*c_k$ for a unique $0\leq k\leq n$, and for each $k$ the space of such objects is the finite discrete set $\Gen_k(T)$.
Let $u_1\colon c_j\inertto T$ and $u_2\colon c_k\inertto T$ be two objects.
By \lk{corollary.7.2.40}{Corollary\nobreakspace 7.2.40\null }, we may compute the mapping space between them in the atomic slice of $(\Mol_n^+)^{\Inert}$ over $T$.
By \lk{section*.776}{Proposition\nobreakspace 7.3.15\null \nobreakspace\textup{{\textup  {(iii)}}\null }}, it is the fibre of $\Map_{\Theta_n}^{\Inert}(c_j,c_k)\to\Gen_j(T)$, $\sigma\mapsto u_2\circ\sigma$, over $u_1$.
We use the list of inert maps between globes in \lk{section*.2502}{Lemma\nobreakspace 20.6.9\null \nobreakspace\textup{{\textup  {(i)}}\null }}.
For $j>k$, there are none, so this fibre is empty.
For $j=k$, the identity is the only one, so this fibre is contractible if $u_1=u_2$ and empty otherwise.
For $j<k$, they are $\sigma_j^-$ and $\sigma_j^+$, which have distinct images in $\Gen_j(T)$ by~\textup{(3)}, so this fibre is contractible or empty.
Hence $(\Atom_n)_{/\Gen(T)}$ is equivalent to the finite cell face poset of $T$.
\end{proof}

\needspace{4\baselineskip}
\begin{proposition}[Exit posets of grid diagrams]
\label{prop:exit-exit-grid}
Let $n\geq0$, let $T\in\Theta_n$, and let $Y$ be a grid diagram on $\R^n$ with $\mol Y\simeq T$ (\lk{theorem.20.1.7}{Theorem\nobreakspace 20.1.7\null }).
Then every stratum of $Y$ is contractible, and $\Exit(\R^n,Y)$ is equivalent to the finite poset of strata of $Y$ ordered by $S\leq S'$ if and only if $S\subseteq\overline{S'}$.
By \lk{theorem.20.6.12}{Theorem\nobreakspace 20.6.12\null } and \lk{section*.2435}{Theorem\nobreakspace 20.2.5\null \nobreakspace\textup{{\textup  {(ii)}}\null }}, this poset is $((\Atom_n)_{/\Gen(T)})^{\op}$.
\end{proposition}
\begin{proof}[prf:exit-exit-grid]
By \lk{corollary.20.6.13}{Corollary\nobreakspace 20.6.13\null } and \lk{lemma.20.7.4}{Lemma\nobreakspace 20.7.4\null }, $\Sing(\Str_k(Y))\simeq\Gen_k(T)$ is homotopy discrete for every $0\leq k\leq n$.
Each stratum is a PL manifold (\lk{section*.2053}{Proposition\nobreakspace 16.4.1\null \nobreakspace\textup{{\textup  {(i)}}\null }}) and hence has a locally finite triangulation (\lk{definition.11.1.6}{Definition\nobreakspace 11.1.6\null }).
Thus each stratum is a weakly contractible CW complex and is contractible by Whitehead's theorem.
By \lk{section*.2435}{Theorem\nobreakspace 20.2.5\null \nobreakspace\textup{{\textup  {(ii)}}\null }}, \lk{theorem.20.6.12}{Theorem\nobreakspace 20.6.12\null }, and \lk{lemma.20.7.4}{Lemma\nobreakspace 20.7.4\null }, $\Exit(\R^n,Y)\simeq\Win(Y)^{\op}\simeq((\Atom_n)_{/\Gen(T)})^{\op}$ is a finite poset whose elements are the strata of $Y$.
For strata $S,S'$ of $Y$ with $x\in S$, an exit path from $x$ into $S'$ implies $x\in S\cap\overline{S'}$ and hence $S\subseteq\overline{S'}$ (\lk{section*.1297}{Proposition\nobreakspace 11.2.31\null \nobreakspace\textup{{\textup  {(ii)}}\null }}).
Conversely, if $S\subseteq\overline{S'}$ with $S\neq S'$, a shrunk basic chart $\varphi\colon U_0\xrightarrow{\cong}V'\times\Cone_{<\varepsilon}(L)$ of $Y$ at $x=\varphi^{-1}(0,0)$ (\lk{lemma.11.2.30}{Lemma\nobreakspace 11.2.30\null }) meets $S'$ in a cone stratum $\varphi^{-1}(V'\times(0,\varepsilon)L')$; picking $y\in L'$ gives the radial exit path $t\mapsto\varphi^{-1}(0,\tfrac12 t\varepsilon y)$ ($t\in[0,1]$) from $x$ into $S'$.
\end{proof}

\begin{corollary}[Computad colimits are exit-path colimits]
\label{cor:exit-computad-exit-colimits}
Let $n\geq0$, let $\cC$ be a small $\infty$-category, and let $D\colon\cC^{\triangleright}\to(\PastR[+]{n})^{\Inert}$ be a cocone.
Then $\Gen\circ\mol\circ D\colon\cC^{\triangleright}\to\Cpd_n$ is a colimit diagram in $\Cpd_n$ if and only if $\Exit_n\circ D\colon\cC^{\triangleright}\to\CatInf$ is a colimit diagram in $\CatInf$ (\lk{construction.20.5.1}{Construction\nobreakspace 20.5.1\null }).
\end{corollary}
\begin{proof}[prf:exit-computad-exit-colimits]
Since $\Cpd_n$ admits all small colimits (\lk{proposition.3.3.22}{Proposition\nobreakspace 3.3.22\null }) and $\Win\simeq(\Atom_n)_{/(\Gen\circ\mol(-))}$ (\lk{section*.2435}{Theorem\nobreakspace 20.2.5\null \nobreakspace\textup{{\textup  {(ii)}}\null }}), applying $(\Atom_n)_{/-}$ (\lk{lemma.20.6.3}{Lemma\nobreakspace 20.6.3\null }) to the comparison morphism $\colim_{\cC}(\Gen\circ\mol\circ D|_{\cC})\to\Gen(\mol D(\infty))$ yields the comparison morphism $\colim_{\cC}(\Win\circ D|_{\cC})\to\Win(D(\infty))$ in $\CatInf$.
Because $(\Atom_n)_{/-}$ is conservative (\lk{lemma.20.6.3}{Lemma\nobreakspace 20.6.3\null }), $\Gen\circ\mol\circ D$ is a colimit diagram if and only if $\Win\circ D$ is.
By \lk{theorem.20.6.12}{Theorem\nobreakspace 20.6.12\null }, $\Win\circ D\simeq\Exit_n^{\op}\circ D$.
Since $(-)^{\op}\colon\CatInf\xrightarrow{\simeq}\CatInf$ is an equivalence, this holds if and only if $\Exit_n\circ D$ is a colimit diagram in $\CatInf$.
\end{proof}

\begin{corollary}[Geometric Seifert--van Kampen descent]
\label{cor:exit-svk-descent}
Let $n\geq0$, let $\cC$ be a small $\infty$-category, and let $D\colon\cC^{\triangleright}\to(\PastR[+]{n})^{\Inert}$ be a cocone with vertex $Y=D(\infty)$.
Write $y\colon\PastR[+]{n}\hookrightarrow\PSh(\PastR[+]{n})$ for the Yoneda embedding, $\Lseg\colon\PSh(\PastR[+]{n})\to\Seg(\PastR[+]{n})$ for the Segal reflection (\lk{notation.20.1.19}{Notation\nobreakspace 20.1.19\null }), and $\rho_n\colon\Mol_n^+\to\Catn{n}$ for the realization functor (\lk{construction.7.1.44}{Construction\nobreakspace 7.1.44\null }).
\begin{enumerate}[label=\textup{(\roman*)}]
  \item\ilb{item:exit-svk-descent-computad-implies-segal-categorical} If $\Gen\circ\mol\circ D$ is a colimit diagram in $\Cpd_n$, then $\Lseg\circ y\circ D$ is a colimit diagram in $\Seg(\PastR[+]{n})$ and $\rho_n\circ\mol\circ D$ is a colimit diagram in $\Catn{n}$.
  \item\ilb{item:exit-svk-descent-exit-path-open-cover-presentation} Suppose $Y\in\Past^+(\FlagR{n})$, $U\colon\cC\to\Open(\R^n)$ is a diagram of open subsets whose point fibres $\cC_x=\{c\in\cC:x\in U(c)\}$ are weakly contractible for all $x\in\R^n$, and $\Exit_n\circ D$ (\lk{construction.20.5.1}{Construction\nobreakspace 20.5.1\null }) is equivalent in $\Fun(\cC^{\triangleright},\CatInf)$ to the open-inclusion cocone $\Exit(U^{\triangleright}(-),Y)$ with $U^{\triangleright}(\infty)=\R^n$.
  Then $\Gen\circ\mol\circ D$, $\Lseg\circ y\circ D$, and $\rho_n\circ\mol\circ D$ are colimit diagrams in $\Cpd_n$, $\Seg(\PastR[+]{n})$, and $\Catn{n}$, respectively.
\end{enumerate}
\end{corollary}
\begin{proof}[prf:exit-svk-descent]
\emph{Assertion~\lk{section*.2520}{\textup{{\textup  {(i)}}\null }}.}
Assume that $\Gen\circ\mol\circ D$ is a colimit diagram in $\Cpd_n$.
Let $F\in\Seg(\PastR[+]{n})$.
By \lk{lemma.20.1.17}{Lemma\nobreakspace 20.1.17\null }, $F\simeq\mol^*G$ for some $G\in\Seg(\Mol_n^+)$.
With $a\colon\Atom_n\hookrightarrow(\Mol_n^+)^{\Inert}$, $j\colon(\Mol_n^+)^{\Inert}\to\Mol_n^+$, and $b=j\circ a$ as in \lk{lemma.7.4.3}{Lemma\nobreakspace 7.4.3\null }, set $K=b^*G\in\PSh(\Atom_n)\simeq\Cpd_n$ (\lk{theorem.3.3.12}{Theorem\nobreakspace 3.3.12\null }).
By \lk{section*.782}{Lemma\nobreakspace 7.4.3\null \nobreakspace\textup{{\textup  {(ii)}}\null }}, $j^*G\xrightarrow{\simeq}a_*K$, and for every $P\in(\Mol_n^+)^{\Inert}$, Yoneda, the adjunction $a^*\dashv a_*$, and \lk{section*.736}{Proposition\nobreakspace 7.2.38\null \nobreakspace\textup{{\textup  {(i)}}\null }} give naturally
\[
  (a_*K)(P)
  \;\simeq\;\Map_{\PSh(\Atom_n)}\bigl(\Map_{(\Mol_n^+)^{\Inert}}(a(-),P),\,K\bigr)
  \;\simeq\;\Map_{\Cpd_n}\bigl(\Gen(P),\,K\bigr).
\]
Thus $F(X)\simeq\Map_{\Cpd_n}(\Gen(\mol X),K)$ naturally in $X\in(\PastR[+]{n})^{\Inert}$; as $\Gen\circ\mol\circ D$ is a colimit diagram, this yields in~$\Spa$ the equivalence
\[
  F(Y)\xrightarrow{\;\simeq\;}\lim_{c\in\cC^{\op}}F\bigl(D(c)\bigr).
\]
Since $\Map_{\Seg(\PastR[+]{n})}(\Lseg(y(X)),F)\simeq F(X)$ naturally in $X$ and $F$, these equivalences for all $F$ say that $\Lseg\circ y\circ D$ is a colimit diagram in $\Seg(\PastR[+]{n})$.
For every $\cD\in\Catn{n}$, \lk{proposition.5.1.8}{Proposition\nobreakspace 5.1.8\null } and \lk{theorem.7.4.7}{Theorem\nobreakspace 7.4.7\null } give the Segal presheaf
\[
  F=\mol^*\rho_n^*\Map_{\Catn{n}}(-,\cD)\in\Seg\bigl(\PastR[+]{n}\bigr).
\]
Specializing the limit equivalence above to this presheaf yields, naturally in $\cD$, the equivalence
\[
  \Map_{\Catn{n}}\bigl(\rho_n(\mol Y),\cD\bigr)
  \xrightarrow{\;\simeq\;}
  \lim_{c\in\cC^{\op}}\Map_{\Catn{n}}\bigl(\rho_n(\mol D(c)),\cD\bigr),
\]
so $\rho_n\circ\mol\circ D$ is a colimit diagram in $\Catn{n}$.

\emph{Assertion~\lk{section*.2521}{\textup{{\textup  {(ii)}}\null }}.}
Since $Y\in\Past^+(\FlagR{n})$ (\lk{definition.13.6.4}{Definition\nobreakspace 13.6.4\null }), $(\R^n,Y)$ is conically $[n]$-stratified with $\Exit(V,Y)=\Sing^{[n]}(V,Y)$ for every open $V\subseteq\R^n$ (\lk{lemma.20.3.4}{Lemma\nobreakspace 20.3.4\null }).
For an ordinary indexing category $\cC$, \lk{theorem.A.12.2}{Theorem\nobreakspace A.12.2\null } gives a colimit cocone $\Exit(U^{\triangleright}(-),Y)$ in $\CatInf$.
For a general $\cC$, we reduce to the ordinary case by a final functor.
Let $\mathcal I=\Delta_{/\cC}$ be the ordinary category of simplices of a simplicial-set model for $\cC$, and let $p\colon N(\mathcal I)\to\cC$ be the final last-vertex map of \cite[{Corollary~6.3.6.5, \href{https://kerodon.net/tag/04JV}{Tag\nobreakspace 04JV}}]{Lur18} and \cite[{Corollary~7.2.1.11, \href{https://kerodon.net/tag/02NA}{Tag\nobreakspace 02NA}}]{Lur18}.
For every $x\in\R^n$, let $\mathcal I_x\subseteq\mathcal I$ be the full subcategory on simplices $\sigma$ with $p(\sigma)\in\cC_x$.
Because $U$ sends every morphism of $\cC$ to an inclusion in $\Open(\R^n)$, $\cC_x$ is a cosieve in $\cC$: every morphism $c\to p(\sigma)$ from $c\in\cC_x$ forces $p(\sigma)\in\cC_x$ and hence $\sigma\in\mathcal I_x$.
Therefore, for every $c\in\cC_x$, the canonical inclusion
\[
  N(\mathcal I_x)\mathop{\times}_{\cC_x}(\cC_x)_{c/}
  \;\xrightarrow{\;\cong\;}\;
  N(\mathcal I)\mathop{\times}_{\cC}\cC_{c/}
\]
is an isomorphism of simplicial sets.
The right-hand side is weakly contractible by finality of $p$ (\lk{section*.3052}{Proposition\nobreakspace A.1.3\null \nobreakspace\textup{{\textup  {(i)}}\null }}), so $p_x\colon N(\mathcal I_x)\to\cC_x$ is final (\lk{section*.3052}{Proposition\nobreakspace A.1.3\null \nobreakspace\textup{{\textup  {(i)}}\null }}) and therefore a weak homotopy equivalence (\cite[{Proposition~7.2.1.5(1), \href{https://kerodon.net/tag/02N5}{Tag\nobreakspace 02N5}}]{Lur18}).
Since $\cC_x$ is weakly contractible, $N(\mathcal I_x)$ is weakly contractible for every $x\in\R^n$.
By the ordinary case applied to $U\circ p\colon\mathcal I\to\Open(\R^n)$, $\Exit((U\circ p)^{\triangleright}(-),Y)$ is a colimit diagram in $\CatInf$.
By finality of $p$ (dual of \cite[{Corollary~7.2.2.3, \href{https://kerodon.net/tag/02XR}{Tag\nobreakspace 02XR}}]{Lur18}), $\Exit(U^{\triangleright}(-),Y)$ is a colimit diagram in $\CatInf$.
Since $\Exit_n\circ D\simeq\Exit(U^{\triangleright}(-),Y)$ in $\Fun(\cC^{\triangleright},\CatInf)$, \lk{corollary.20.7.6}{Corollary\nobreakspace 20.7.6\null } shows that $\Gen\circ\mol\circ D$ is a colimit diagram, and~\lk{section*.2520}{\textup{{\textup  {(i)}}\null }} yields the other two colimit conclusions.
\end{proof}

\begin{corollary}[Constructible sheaves are computads over the generators]
\label{cor:exit-constructible-sheaves}
Let $n\geq0$ and let $Y\in\PastR{n}_0$.
The composite of exodromy (\lk{theorem.A.12.3}{Theorem\nobreakspace A.12.3\null }), \lk{theorem.20.6.12}{Theorem\nobreakspace 20.6.12\null }, \lk{section*.2435}{Theorem\nobreakspace 20.2.5\null \nobreakspace\textup{{\textup  {(ii)}}\null }}, and \lk{proposition.3.3.23}{Proposition\nobreakspace 3.3.23\null } is an equivalence of $\infty$-categories
\[
  \Shv^{\mathrm{cbl}}(\R^n,Y)\;\xrightarrow{\;\simeq\;}\;(\Cpd_n)_{/\Gen(\mol Y)}
\]
(\lk{notation.20.3.2}{Notation\nobreakspace 20.3.2\null }).
For every zoom $Z(e,\varphi)\colon e^*Y\inertto Y$ (\lk{definition.18.3.1}{Definition\nobreakspace 18.3.1\null }, \lk{definition.18.4.4}{Definition\nobreakspace 18.4.4\null }), this equivalence intertwines open restriction
\[
  e^*\colon\Shv^{\mathrm{cbl}}(\R^n,Y)\longrightarrow\Shv^{\mathrm{cbl}}(\R^n,e^*Y)
\]
with pullback along $g=\Gen(\mol Z(e,\varphi))\colon\Gen(\mol(e^*Y))\to\Gen(\mol Y)$ on slice computads.
\end{corollary}
\begin{proof}[prf:exit-constructible-sheaves]
The space $\R^n$ is metrizable, hence paracompact, and every open subset of $\R^n$ is $F_\sigma$.
The space $\R^n$ is locally contractible, hence locally of singular shape.
The pair $(\R^n,Y)$ is conically stratified over the finite poset $[n]$ (\lk{lemma.20.3.4}{Lemma\nobreakspace 20.3.4\null }), which satisfies the ascending chain condition.
Because distinct $d$-strata in $Y\in\PLStrat$ are mutually separated (\lk{section*.1297}{Proposition\nobreakspace 11.2.31\null \nobreakspace\textup{{\textup  {(ii)}}\null }}), local constancy on every stratum coincides with local constancy on each $Y_d=\Str_{n-d}(Y)=\coprod_{\dim S=d}S$.
By \lk{theorem.A.12.3}{Theorem\nobreakspace A.12.3\null }, \lk{theorem.20.6.12}{Theorem\nobreakspace 20.6.12\null }, \lk{section*.2435}{Theorem\nobreakspace 20.2.5\null \nobreakspace\textup{{\textup  {(ii)}}\null }}, and \lk{proposition.3.3.23}{Proposition\nobreakspace 3.3.23\null }, we obtain the composite equivalence
\begin{equations*}[rL]
  \Shv^{\mathrm{cbl}}(\R^n,Y)
  &\;\simeq\;\Fun\bigl(\Exit(\R^n,Y),\Spa\bigr)
  \;\simeq\;\PSh\bigl(\Win(Y)\bigr)\\
  &\;\simeq\;\PSh\bigl((\Atom_n)_{/\Gen(\mol Y)}\bigr)
  \;\simeq\;(\Cpd_n)_{/\Gen(\mol Y)}.
\end{equations*}
For every zoom $Z(e,\varphi)\colon e^*Y\inertto Y$, the open image $e(\R^n)\subseteq\R^n$ is $F_\sigma$, so \lk{theorem.A.12.4}{Theorem\nobreakspace A.12.4\null } and \lk{section*.2485}{Proposition\nobreakspace 20.5.5\null \nobreakspace\textup{{\textup  {(ii)}}\null }} identify open restriction $e^*$ with precomposition along $\Exit(e)\colon\Exit(\R^n,e^*Y)\to\Exit(\R^n,Y)$.
Under \lk{theorem.20.6.12}{Theorem\nobreakspace 20.6.12\null } and \lk{section*.2435}{Theorem\nobreakspace 20.2.5\null \nobreakspace\textup{{\textup  {(ii)}}\null }}, this corresponds to precomposition $(g_*)^*$ along the postcomposition functor
\[
  g_*\colon(\Atom_n)_{/\Gen(\mol(e^*Y))}\longrightarrow(\Atom_n)_{/\Gen(\mol Y)},
\]
where $g=\Gen(\mol Z(e,\varphi))$.
By contravariant naturality in \lk{proposition.3.3.23}{Proposition\nobreakspace 3.3.23\null }, $(g_*)^*$ corresponds to pullback $g^*$ on slice computads.
\end{proof}

\endgroup 
\begingroup 
\nn{}

\chapter{Configurations and moduli of strata}\label{chap:strata-applications}

For $n\geq1$ and a space $E$, the space $\Map(c_n,\Bdeloop{n}\angles{E})$ is naturally equivalent to the space of finite configurations of points in $\R^n$ labelled by $E$ (\lk{theorem.21.1.12}{Theorem\nobreakspace 21.1.12\null }).
This configuration space is the underlying space of the free $\mathbb E_n$-algebra on $E$ (\lk{remark.21.1.14}{Remark\nobreakspace 21.1.14\null }).
For a composite of $k$ walking scalar cells, the moduli component is $\Conf_k(\R^n)/\fS_k$ (\lk{proposition.21.1.19}{Proposition\nobreakspace 21.1.19\null }).
For $n\geq3$, these components show that $\Mol_n$ is not equivalent to a $1$-category (\lk{corollary.21.1.22}{Corollary\nobreakspace 21.1.22\null }).
In the same range, realization fails to be a monomorphism on maps from the top globe into the two-scalar composite (\lk{corollary.21.1.23}{Corollary\nobreakspace 21.1.23\null }).
For $n\geq5$, the doubled two-scalar diagram has moduli component $L_0(\R P^2)$, which has no finite-dimensional CW model (\lk{counterexample.21.2.9}{Counterexample\nobreakspace 21.2.9\null }).

This chapter relies on \lk{section.A.1}{Section\nobreakspace A.1\null }, \lk{section.A.9}{Section\nobreakspace A.9\null }, \lk{section.A.10}{Section\nobreakspace A.10\null }, and \lk{section.A.11}{Section\nobreakspace A.11\null } of the literature appendix.

\section[Configurations and free \texorpdfstring{$\mathbb E_n$}{En}-algebras]{Configurations, free \texorpdfstring{$\mathbb E_n$}{En}-algebras, and walking scalar cells}\label{sec:cdict-configurations-bubbles}

\begin{notation}[Free $n$-fold deloopings and configuration spaces]
\label{not:cdict-scalar-category}
For $n\geq1$ and $E\in\Spa$, we write
\[
  \Bdeloop{n}\angles{E}=\{\bullet\}[\partial_E]\in\Free_n
\]
for the free $(\infty,n)$-category generated by a single object $\{\bullet\}\in\Free_{n-1}$, no $j$-generators for $0<j<n$, and $E$ as its space of $n$-generators with constant boundary $\partial_E\colon E\to\Map(\partial c_n,\{\bullet\})$ (\lk{definition.2.1.2}{Definition\nobreakspace 2.1.2\null }), where $\Map(\partial c_n,\{\bullet\})\simeq\ast$ because $\{\bullet\}$ is terminal (\lk{section*.74}{Lemma\nobreakspace 1.1.29\null \nobreakspace\textup{{\textup  {(v)}}\null }}).
For $k\geq0$, write $\Conf_k(\R^n)=\{(x_1,\ldots,x_k)\in(\R^n)^k:x_r\neq x_s\text{ for }r\neq s\}$ for the ordered configuration space of $k$ distinct points in $\R^n$, equipped with its free action of the symmetric group $\fS_k$, and write
\[
  \operatorname{UConf}(\R^n)=\coprod_{k\geq0}\Conf_k(\R^n)/\fS_k
\]
for the unordered configuration space of finite subsets of $\R^n$.
\end{notation}

\needspace{4\baselineskip}
\subsection{Topological inputs}\label{subsec:cdict-topological-inputs}

\needspace{5\baselineskip}

\begin{lemma}[Homotopy orbits of free actions]
\label{lem:cdict-free-orbits}
Let $G$ be a finite group acting on a topological space $M$ such that every $x\in M$ has an open neighbourhood $U$ with $gU\cap U=\varnothing$ for every $g\neq1$ in $G$.
\begin{enumerate}[label=\textup{(\roman*)}]
  \item\ilb{item:cdict-free-orbits-bundle}
    The quotient map $q\colon M\to M/G$ is a principal $G$-bundle, that is, a $G$-covering map.
  \item\ilb{item:cdict-free-orbits-equivalence}
    The map $M_{hG}=M\times_G EG\to M/G$ induced by $EG\to\ast$ is an equivalence in $\Spa$.
\end{enumerate}
\end{lemma}
\begin{proof}[prf:cdict-free-orbits]
\emph{Assertion~\lk{section*.2524}{\textup{{\textup  {(i)}}\null }}.}
For every $x\in M$, choose an open neighbourhood $U$ with $gU\cap U=\varnothing$ for all $g\neq1$ in $G$.
Then $q^{-1}(q(U))=\coprod_{g\in G}gU$ is open in $M$, so $q(U)$ is open in $M/G$, and the map $q(U)\times G\to q^{-1}(q(U))$, $(q(u),g)\mapsto gu$, is a $G$-equivariant homeomorphism over $q(U)$.
Hence $q\colon M\to M/G$ is a principal $G$-bundle.

\emph{Assertion~\lk{section*.2525}{\textup{{\textup  {(ii)}}\null }}.}
By~\lk{section*.2524}{\textup{{\textup  {(i)}}\null }}, the map $M_{hG}=M\times_G EG\to M/G$ induced by $EG\to\ast$ is a fibre bundle with weakly contractible fibre $EG\simeq\ast$, and is therefore an equivalence in $\Spa$.
\end{proof}

\begin{lemma}[The antipodal quotient is a two-sheeted fibration]
\label{lem:strata-antipodal-covering}
Let $d\geq1$, let $\R P^{d-1}$ be the quotient of $S^{d-1}$ by the antipodal identification $v\sim-v$, and let $q\colon S^{d-1}\to\R P^{d-1}$ be the quotient map.
\begin{enumerate}[label=\textup{(\roman*)}]
  \item\ilb{item:strata-antipodal-covering-serre}
    For $1\leq i\leq d$, the sets $U_i=\{[x]\in\R P^{d-1}:x_i\neq0\}$ form an open cover of $\R P^{d-1}$ with $q^{-1}(U_i)=H_{i,+}\amalg H_{i,-}$, where $H_{i,\pm}=\{x\in S^{d-1}:\pm x_i>0\}$ and $q|_{H_{i,\pm}}\colon H_{i,\pm}\xrightarrow{\cong}U_i$ is a homeomorphism.
    In particular, $q$ is a two-sheeted bundle projection and a Serre fibration, and every fibre of $q$ has cardinality two.
  \item\ilb{item:strata-antipodal-covering-pullbacks}
    For every continuous map $g\colon Y\to\R P^{d-1}$, the strict topological pullback square of $q$ along $g$ is a pullback square in $\Spa$.
    In particular, the fibre of $q$ in $\Spa$ over every point is the discrete two-point space.
  \item\ilb{item:strata-antipodal-covering-homotopy}
    For every $x_0\in S^{d-1}$ and every $r\geq2$, the induced map $q_*\colon\pi_r(S^{d-1},x_0)\to\pi_r(\R P^{d-1},q(x_0))$ is an isomorphism.
\end{enumerate}
\end{lemma}
\begin{proof}[prf:strata-antipodal-covering]
\emph{Assertion~\lk{section*.2527}{\textup{{\textup  {(i)}}\null }}.}
The space $\R P^{d-1}$ is Hausdorff: given distinct points $[x],[y]\in\R P^{d-1}$, choose $\varepsilon>0$ with $2\varepsilon<\min(\norm{x-y},\norm{x+y})$.
Then $q^{-1}(q(B(x,\varepsilon)))=B(x,\varepsilon)\cup B(-x,\varepsilon)$ is open in $S^{d-1}$ and disjoint from $B(y,\varepsilon)\cup B(-y,\varepsilon)$, so $q(B(x,\varepsilon))$ and $q(B(y,\varepsilon))$ are disjoint open neighbourhoods of $[x]$ and $[y]$.
For each $1\leq i\leq d$, the preimage $q^{-1}(U_i)=H_{i,+}\amalg H_{i,-}$ is open in $S^{d-1}$, so $U_i$ is open in $\R P^{d-1}$, and the sets $U_1,\ldots,U_d$ cover $\R P^{d-1}$.
For each sign $\tau\in\{+,-\}$, the restriction $q|_{H_{i,\tau}}\colon H_{i,\tau}\to U_i$ is a homeomorphism with continuous inverse $[x]\mapsto\tau\operatorname{sgn}(x_i)x$.
Thus the map $U_i\times\{+,-\}\to q^{-1}(U_i)$, $([x],\tau)\mapsto\tau\operatorname{sgn}(x_i)x$, is a homeomorphism over $U_i$.
Hence $q$ is a two-sheeted bundle projection between Hausdorff spaces, and it is a Serre fibration by \lk{proposition.A.10.2}{Proposition\nobreakspace A.10.2\null }, with fibre $\{v,-v\}$ over $[v]$.

\emph{Assertion~\lk{section*.2528}{\textup{{\textup  {(ii)}}\null }}.}
Fix a continuous map $g\colon Y\to\R P^{d-1}$.
Because $\Sing$ is a right adjoint, it sends the strict topological pullback square of $q$ along $g$ to a pullback square in $\sSet$, whose right leg $\Sing q$ is a Kan fibration by~\lk{section*.2527}{\textup{{\textup  {(i)}}\null }} and \lk{proposition.A.9.9}{Proposition\nobreakspace A.9.9\null }.
By \lk{lemma.13.1.2}{Lemma\nobreakspace 13.1.2\null }, this pullback square in $\sSet$ realizes to a pullback square in $\Spa$.
Comparing with the original square along the natural weak homotopy equivalence $\abs{\Sing(-)}\xrightarrow{\simeq}\id$ (\lk{proposition.A.9.9}{Proposition\nobreakspace A.9.9\null }) shows that the strict topological pullback square is a pullback square in $\Spa$.
For every $[v]\in\R P^{d-1}$, taking $Y=\{[v]\}$ shows that the fibre of $q$ in $\Spa$ over $[v]$ is the discrete two-point space $\{v,-v\}$.

\emph{Assertion~\lk{section*.2529}{\textup{{\textup  {(iii)}}\null }}.}
Fix $x_0\in S^{d-1}$ and $r\geq2$.
By~\lk{section*.2527}{\textup{{\textup  {(i)}}\null }} and \lk{proposition.A.10.3}{Proposition\nobreakspace A.10.3\null }, the long exact sequence of homotopy groups of the Serre fibration $q$ at $x_0$ contains the exact segment
\[
  \pi_r\bigl(\{x_0,-x_0\},x_0\bigr)
  \longrightarrow\pi_r(S^{d-1},x_0)
  \xrightarrow{\;q_*\;}\pi_r\bigl(\R P^{d-1},q(x_0)\bigr)
  \longrightarrow\pi_{r-1}\bigl(\{x_0,-x_0\},x_0\bigr).
\]
Because $\{x_0,-x_0\}$ is discrete and $r-1\geq1$, both outer groups vanish, so $q_*$ is an isomorphism.
\end{proof}

\begin{notation}[PL singular simplices]
\label{not:cdict-pl-singular-simplices}
For $N\geq0$ and an open subset $U\subseteq\R^N$, write $\Sing_{\PL}(U)\subseteq\Sing(U)$ for the simplicial subset of PL maps $\abs{\Delta^p}\to U$ ($p\geq0$).
\end{notation}

\begin{lemma}[PL singular simplices of an open subset of $\R^N$]
\label{lem:cdict-pl-singular-open}
Let $N\geq0$ and let $U\subseteq\R^N$ be open.
Then the inclusion $\Sing_{\PL}(U)\hookrightarrow\Sing(U)$ (\lk{notation.21.1.4}{Notation\nobreakspace 21.1.4\null }) is a weak equivalence.
\end{lemma}
\begin{proof}[prf:cdict-pl-singular-open]
We verify the finite relative test of \lk{lemma.14.1.4}{Lemma\nobreakspace 14.1.4\null }.
Let $(L_0,L)$ be a finite ordered simplicial pair and let $f\colon\abs L\to U$ be continuous and PL on $\abs{L_0}$.
Choose $\varepsilon>0$ such that $B(f(x),\varepsilon)\subseteq U$ for every $x\in\abs L$.
Subdivide $L$ so that $f$ is affine on each simplex of $L_0$ and the image of every simplex has diameter less than $\varepsilon/2$ (\lk{proposition.A.11.10}{Proposition\nobreakspace A.11.10\null }, \lk{proposition.A.11.11}{Proposition\nobreakspace A.11.11\null }, \lk{proposition.A.11.6}{Proposition\nobreakspace A.11.6\null }).
Let $f'$ be the vertexwise affine approximation of $f$.
The straight-line homotopy from $f$ to $f'$ is constant on $\abs{L_0}$ and takes values in $U$: since $f'(x)$ is a convex combination of values of $f$ at the vertices of a simplex containing $x$, we have $\norm{f'(x)-f(x)}<\varepsilon/2$, so the segment from $f(x)$ to $f'(x)$ lies in $B(f(x),\varepsilon)\subseteq U$.
Triangulate $\abs L\times[0,1]$ relative to $L$ at the bottom and to the subdivision at the top, compatibly with $\abs{L_0}\times[0,1]$ (\lk{proposition.A.11.11}{Proposition\nobreakspace A.11.11\null }).
Extend the vertex order of the bottom to a total order of the vertices of this triangulation.
Restricting the straight-line homotopy to the ordered simplices gives a simplicial map to $\Sing(U)$ with the prescribed bottom map.
This map carries the top and the side over $L_0$ into $\Sing_{\PL}(U)$, because the homotopy is PL there.
Its realization is a homotopy through commutative squares, and the realization of the top map is a diagonal lift of the final square (\lk{definition.14.1.3}{Definition\nobreakspace 14.1.3\null }).
\end{proof}

\begin{lemma}[Open cubes are truncated cones on their boundaries]
\label{lem:cdict-cube-cone}
Let $n\geq1$ and $\varepsilon>0$, and triangulate $\partial D^n$ by a finite complex $K$ of linear simplices, each contained in a facet $\{x_i=\pm1\}$ of $D^n$.
Then the map
\[
  c\colon\Cone(K)\longrightarrow\R^n,
  \qquad
  t\longmapsto\sum_v t_v\,v
\]
(summed over the vertices $v$ of $K$) is a PL isomorphism satisfying $\norm{c(t)}_\infty=\rho_K(t)$, and restricts to a PL isomorphism $c\colon\Cone_{<\varepsilon}(\partial D^n)\xrightarrow{\cong}(-\varepsilon,\varepsilon)^n$ fixing $0$ (\lk{definition.11.1.28}{Definition\nobreakspace 11.1.28\null }, \lk{construction.11.1.31}{Construction\nobreakspace 11.1.31\null }).
\end{lemma}
\begin{proof}[prf:cdict-cube-cone]
The map $c$ is linear on each orthant face of $\Cone(K)$, and its inverse is linear on the cone over each simplex of $K$, so $c$ is a PL isomorphism (\lk{definition.11.1.28}{Definition\nobreakspace 11.1.28\null }, \lk{construction.11.1.31}{Construction\nobreakspace 11.1.31\null }).
If $\supp(t)$ spans a simplex of $K$ in $\{x_i=\pm1\}$, then the $i$th coordinate of $\sum_v t_v\,v$ is $\pm\rho_K(t)$ and every other coordinate has absolute value at most $\rho_K(t)$, so $\norm{c(t)}_\infty=\rho_K(t)$.
Restricting to $\{\rho_K<\varepsilon\}$ yields the PL isomorphism $c\colon\Cone_{<\varepsilon}(\partial D^n)\xrightarrow{\cong}(-\varepsilon,\varepsilon)^n$ fixing $0$.
\end{proof}

\begingroup 
\nn{}

\begin{proposition}[{Connectivity of Euclidean configuration spaces, \cite[{Theorem~6 and Corollary~7.1, p.~117}]{FN62}}]
\label{src:strata-fn62-configurations}
Let $d\geq2$ and $k\geq0$.
Then $\Conf_k(\R^d)$ is $(d-2)$-connected: in the notation of \cite{FN62} ($\Conf_k(\R^d)=F_{0,k}(E^d)$), for $k\geq2$ the results \cite[{Theorem~6 and Corollary~7.1, p.~117}]{FN62} and their proofs show that $F_{0,k}(M)$ is $\min(r-2,j)$-connected for every $j$-connected $r$-manifold $M$ (take $M=E^d$, $r=d$, and $j=d-2$), while $\Conf_0(\R^d)=\ast$ and $\Conf_1(\R^d)=\R^d$.
\end{proposition}

\begin{proposition}[{Planar unordered configurations and braid groups, \cite[{Corollary~2.1, p.~113 and Theorem~8, p.~118}]{FN62}}]
\label{src:strata-fn62-braids}
For every $k\geq2$, the unordered configuration space $\Conf_k(\R^2)/\fS_k$ is a $K(\Br_k,1)$ for the braid group $\Br_k=\pi_1(\Conf_k(\R^2)/\fS_k)$: \cite[{Corollary~2.1, p.~113}]{FN62} with $r=2$ gives $\pi_i(F_{0,k}(E^2))\cong0$ for $i\geq2$, combined with the covering $F_{0,k}(E^2)\to B_{0,k}(E^2)$ in the proof of \cite[{Theorem~8, p.~118}]{FN62}.
\end{proposition}

\begin{proposition}[{Universal covering of unordered Euclidean configurations, \cite[{Theorem~9, p.~118}]{FN62}}]
\label{src:strata-fn62-universal-cover}
For all $d\geq3$ and $k\geq2$, the quotient map $\Conf_k(\R^d)\to\Conf_k(\R^d)/\fS_k$ is the universal covering with deck group $\fS_k$, by \cite[{Theorem~9, p.~118}]{FN62} and its proof for the $1$-connected $d$-manifold $E^d$.
\end{proposition}

\endgroup 

\needspace{4\baselineskip}
\subsection{Configurations, free \texorpdfstring{$\mathbb E_n$}{En}-algebras, and walking scalar cells}\label{subsec:cdict-configurations-scalars}

\begin{definition}[Point diagrams]
\label{def:cdict-point-diagrams}
Let $n\geq2$.
A compact pasting diagram $Y\in\Past(\FlagR{n})$ is a \emph{point diagram} if every stratum of $Y$ has relative dimension $0$ or $n$.
Write $\PastR{n}_{0,\mathrm{pt}}\subseteq\PastR{n}_0$ for the union of path components of point diagrams, and $\Mol_{n,\mathrm{pt}}\hookrightarrow\Mol_n$ for the full subcategory of $n$-molecules $Q$ with $\Gen_j(Q)=\varnothing$ for $0<j<n$.
\end{definition}

\needspace{4\baselineskip}
\begin{proposition}[Point diagrams are configurations]
\label{prop:cdict-point-configurations}
Let $n\geq2$ (\lk{notation.21.1.1}{Notation\nobreakspace 21.1.1\null }, \lk{definition.21.1.10}{Definition\nobreakspace 21.1.10\null }).
\begin{enumerate}[label=\textup{(\roman*)}]
  \item\ilb{item:cdict-point-configurations-equivalence}
    There is an equivalence
    \[
      \mathrm{pt}\colon\operatorname{UConf}(\R^n)\xrightarrow{\;\simeq\;}\PastR{n}_{0,\mathrm{pt}}
    \]
    whose homotopy inverse sends each point diagram to the configuration $[x_1,\ldots,x_k]$ of its strata of relative dimension~$0$, $\{x_1\},\ldots,\{x_k\}$.
  \item\ilb{item:cdict-point-configurations-molecules}
    The functor $\mol$ (\lk{theorem.15.4.2}{Theorem\nobreakspace 15.4.2\null }) restricts to an equivalence $\PastR{n}_{0,\mathrm{pt}}\xrightarrow{\simeq}\Mol_{n,\mathrm{pt}}^{\simeq}$.
  \item\ilb{item:cdict-point-configurations-top-generators}
    The functor $C\mapsto\Gen_n(\mol\mathrm{pt}(C))$ on $\operatorname{UConf}(\R^n)$ is classified by the tautological covering
    \[
      \coprod_{k\geq0}\Conf_k(\R^n)\mathop{\times}_{\fS_k}\{1,\ldots,k\}\longrightarrow\operatorname{UConf}(\R^n),
    \]
    whose fibre over $[x_1,\ldots,x_k]$ is $\{x_1,\ldots,x_k\}$.
\end{enumerate}
\end{proposition}
\begin{proof}[prf:cdict-point-configurations]
\emph{Step~1a: the strata of relative dimension~$0$ of a point family are disjoint graphs of PL maps.}
Let $\Past(\FlagR{n}\times\Delta^\bullet)_{\mathrm{pt}}\subseteq\Past(\FlagR{n}\times\Delta^\bullet)$ be the union of simplicial components spanned by point diagrams.
Let $F\in\Past(\FlagR{n}\times\Delta^p)_{\mathrm{pt}}$.
By external splitting (\lk{section*.1557}{Proposition\nobreakspace 13.10.1\null \nobreakspace\textup{{\textup  {(ii)}}\null }}) and finiteness of strata of $\widehat{F_0}$ on compact $D^n$ (\lk{theorem.13.8.11}{Theorem\nobreakspace 13.8.11\null }, \lk{definition.11.2.10}{Definition\nobreakspace 11.2.10\null }), the strata of $F$ of relative dimension~$0$ are the graphs $\Gamma_1,\ldots,\Gamma_k$ of $k\geq0$ PL maps $g_1,\ldots,g_k\colon\Delta^p\to\R^n$ with $g_r(q)\neq g_s(q)$ for all $q\in\Delta^p$ and $r\neq s$.
Because $n\geq2$, the complement $(\R^n\times\Delta^p)\setminus\bigcup_{r=1}^k\Gamma_r$ is connected, so it forms the unique stratum of $F$ of relative dimension~$n$.
Sending $F$ to $[g_1,\ldots,g_k]$ therefore defines a map from $\Past(\FlagR{n}\times\Delta^p)_{\mathrm{pt}}$ to $\coprod_{k\geq0}(\Sing_{\PL}(\Conf_k(\R^n))/\fS_k)_p$.

\emph{Step~1b: a PL configuration simplex defines a point family.}
Conversely, let
\[
  [g_1,\ldots,g_k]\in\bigl(\Sing_{\PL}(\Conf_k(\R^n))/\fS_k\bigr)_p,
\]
with $\Conf_k(\R^n)$ open in $\R^{nk}$ (\lk{notation.21.1.4}{Notation\nobreakspace 21.1.4\null }).
There is $R>0$ such that the graph $\Gamma_r$ of every $g_r$ lies in $(-R,R)^n\times\Delta^p$, and these compact subpolyhedral graphs are subcomplexes of one locally finite triangulation (\lk{proposition.A.11.1}{Proposition\nobreakspace A.11.1\null }, \lk{proposition.A.11.8}{Proposition\nobreakspace A.11.8\null }, \lk{proposition.A.11.13}{Proposition\nobreakspace A.11.13\null }).
Choose $\varepsilon>0$ such that $2\varepsilon<\norm{g_r(q)-g_s(q)}_\infty$ for every $q\in\Delta^p$ and every $1\leq r<s\leq k$.
Such a choice exists by compactness and disjointness of the graphs; for $k\leq1$ the condition is vacuous.
For $1\leq r\leq k$, the map
\[
  \phi_r\colon\bigl\{(x,q)\in\R^n\times\Delta^p:\norm{x-g_r(q)}_\infty<\varepsilon\bigr\}\longrightarrow\Delta^p\times(-\varepsilon,\varepsilon)^n,
  \qquad
  (x,q)\longmapsto\bigl(q,x-g_r(q)\bigr),
\]
is a PL homeomorphism carrying $\Gamma_r$ onto $\Delta^p\times\{0\}$.
By the choice of $\varepsilon$, the domains of $\phi_1,\ldots,\phi_k$ are pairwise disjoint.

Let $E$ be the partition of $\R^n\times\Delta^p$ into $\Gamma_1,\ldots,\Gamma_k$ and $W=(\R^n\times\Delta^p)\setminus\bigcup_{r=1}^k\Gamma_r$.
Every fibre of $W\to\Delta^p$ is the complement of finitely many points in $\R^n$, and it is path-connected because $n\geq2$.
All these fibres meet $\{a\}\times\Delta^p$ for a fixed $a\in\R^n$ with $\norm{a}_\infty>R$, so $W$ is connected.

Give $\partial D^n$ the trivial partition.
Let $c\colon\Cone_{<\varepsilon}(\partial D^n)\xrightarrow{\cong}(-\varepsilon,\varepsilon)^n$ be the PL isomorphism of \lk{lemma.21.1.6}{Lemma\nobreakspace 21.1.6\null }, and let $\operatorname{sh}_\varepsilon\colon\Cone(\partial D^n)\xrightarrow{\cong}\Cone_{<\varepsilon}(\partial D^n)$ be a stratified shrinking (\lk{lemma.11.2.38}{Lemma\nobreakspace 11.2.38\null }).
Then $E$ has a row chart over the single row $\Delta^p$ at every point (\lk{definition.13.2.16}{Definition\nobreakspace 13.2.16\null }):
\begin{enumerate}[label=\textup{(\alph*)}]
  \item At a point of $\Gamma_r$, the composite
  \[
    \Delta^p\times\Cone(\partial D^n)
    \xrightarrow{\;\id\times(c\circ\operatorname{sh}_\varepsilon)\;}
    \Delta^p\times(-\varepsilon,\varepsilon)^n
    \xrightarrow{\;\phi_r^{-1}\;}
    \R^n\times\Delta^p
  \]
  is a row chart of spatial dimension~$0$: it carries $\Delta^p\times\{0\}$ onto $\Gamma_r$ and the rest into $W$, and $\partial D^n$ is connected.
  \item At a point of $W$, the inclusion of a connected open neighbourhood $V\subseteq W$ is a row chart of spatial dimension~$n$ with empty link.
\end{enumerate}
The polyhedra $\Delta^p$ and $V$ are PL manifolds with boundary (\lk{lemma.11.2.40}{Lemma\nobreakspace 11.2.40\null }), and composing the inverses of these row charts with centred charts of $\Delta^p$ and $V$ gives basic charts of $E$ at every point (\lk{definition.11.2.25}{Definition\nobreakspace 11.2.25\null }).
Hence $E$ is a substratification of $\R^n\times\Delta^p$ (\lk{lemma.11.3.11}{Lemma\nobreakspace 11.3.11\null }, \lk{definition.13.2.11}{Definition\nobreakspace 13.2.11\null }), and by \lk{corollary.13.4.44}{Corollary\nobreakspace 13.4.44\null } it is a flagged-stratified family.
Every set $\{\pm x_i>R\}\times\Delta^p$ lies in $W$, so $R$ is an end radius (\lk{definition.13.6.2}{Definition\nobreakspace 13.6.2\null }), and $E\in\Past(\FlagR{n}\times\Delta^p)_{\mathrm{pt}}$.

\emph{Step~1c: a strict isomorphism of simplicial sets.}
By Step~1a, a point family is determined by its strata of relative dimension~$0$, so the assignments of Steps~1a and~1b are mutually inverse and commute with pullback along all simplicial operators.
This yields a strict isomorphism of simplicial sets
\[
  \coprod_{k\geq0}\Sing_{\PL}\bigl(\Conf_k(\R^n)\bigr)/\fS_k
  \xrightarrow{\;\cong\;}
  \Past(\FlagR{n}\times\Delta^\bullet)_{\mathrm{pt}}.
\]

\emph{Step~2: proof of~\lk{section*.2533}{\textup{{\textup  {(i)}}\null }}.}
Let $k\geq0$, put $X=\Sing_{\PL}(\Conf_k(\R^n))$, and let $\fS_k$ act on $X$ and on $\Conf_k(\R^n)$ by permuting the points.
By \lk{lemma.21.1.5}{Lemma\nobreakspace 21.1.5\null } and \lk{proposition.A.9.9}{Proposition\nobreakspace A.9.9\null }, the $\fS_k$-equivariant composite
\[
  f\colon\abs{X}\xrightarrow{\;\simeq\;}\abs{\Sing(\Conf_k(\R^n))}\xrightarrow{\;\simeq\;}\Conf_k(\R^n)
\]
is an equivalence.
We check the hypothesis of \lk{lemma.21.1.2}{Lemma\nobreakspace 21.1.2\null } for the finite group $\fS_k$ acting on $\Conf_k(\R^n)$ and on $\abs X$.
Let $y\in\Conf_k(\R^n)$, let $\delta>0$ satisfy $2\delta<\norm{y_r-y_s}$ for all $r\neq s$, and put $V=\prod_{r=1}^k B(y_r,\delta)$.
For $g\neq1$ in $\fS_k$, there is $r$ with $g^{-1}(r)\neq r$, and $B(y_{g^{-1}(r)},\delta)\cap B(y_r,\delta)=\varnothing$, so $gV\cap V=\varnothing$.
For $x\in\abs X$, put $U=f^{-1}(V)$ with $y=f(x)$.
By equivariance, $gU\cap U=f^{-1}(gV\cap V)=\varnothing$ for every $g\neq1$ in $\fS_k$.
Hence \lk{section*.2525}{Lemma\nobreakspace 21.1.2\null \nobreakspace\textup{{\textup  {(ii)}}\null }} gives equivalences $\abs X_{h\fS_k}\simeq\abs X/\fS_k$ and $\Conf_k(\R^n)_{h\fS_k}\simeq\Conf_k(\R^n)/\fS_k$.
Since geometric realization preserves colimits, $\abs X/\fS_k\cong\abs{X/\fS_k}$.
The equivalence $f$ induces an equivalence $\abs X_{h\fS_k}\simeq\Conf_k(\R^n)_{h\fS_k}$, so by two-out-of-three the induced map $\abs{X/\fS_k}\cong\abs X/\fS_k\to\Conf_k(\R^n)/\fS_k$ is an equivalence.
With Step~1c, this gives the equivalences
\[
  \operatorname{UConf}(\R^n)
  \xleftarrow{\;\simeq\;}
  \coprod_{k\geq0}\abs[\big]{\Sing_{\PL}\bigl(\Conf_k(\R^n)\bigr)/\fS_k}
  \xrightarrow{\;\cong\;}
  \PastR{n}_{0,\mathrm{pt}}.
\]
Let $\mathrm{pt}$ be the composite of the inverse of the left equivalence with the right isomorphism.
Its homotopy inverse is the inverse of the right isomorphism followed by the left equivalence.
By Step~1c, the inverse of the right isomorphism sends the point diagram whose strata of relative dimension~$0$ are $\{x_1\},\ldots,\{x_k\}$ to the constant $0$-simplex at $[x_1,\ldots,x_k]$, and the left equivalence sends this $0$-simplex to $[x_1,\ldots,x_k]$.

\emph{Step~3: proofs of~\lk{section*.2534}{\textup{{\textup  {(ii)}}\null }} and~\lk{section*.2535}{\textup{{\textup  {(iii)}}\null }}.}
For every compact pasting diagram $Y$, \lk{corollary.20.6.13}{Corollary\nobreakspace 20.6.13\null } identifies $\Gen_j(\mol Y)$ with $\Str_j(Y)$.
Hence $\mol$ restricts to an equivalence $\PastR{n}_{0,\mathrm{pt}}\xrightarrow{\simeq}\Mol_{n,\mathrm{pt}}^{\simeq}$, proving~\lk{section*.2534}{\textup{{\textup  {(ii)}}\null }}.
Over a $p$-simplex $[g_1,\ldots,g_k]\in(\Sing_{\PL}(\Conf_k(\R^n))/\fS_k)_p$, the union of the strata of relative dimension~$0$ (codimension~$n$ in \lk{section*.2488}{Corollary\nobreakspace 20.5.6\null \nobreakspace\textup{{\textup  {(i)}}\null }}) is the disjoint union $\coprod_{r=1}^k\Gamma_r$ of the point graphs.
Each graph $\Gamma_r$ is open and closed in this union, so a continuous section $x\colon\abs{\Delta^p}\to\R^n$ landing in the strata of relative dimension~$0$ equals $g_r$ for a unique index $r\in\{1,\ldots,k\}$.
Pull the degree-$0$ Kan fibration $\pi_0^{(n)}$ of \lk{section*.2489}{Corollary\nobreakspace 20.5.6\null \nobreakspace\textup{{\textup  {(ii)}}\null }} back along the inclusion of the $k$-point summand of Step~1c into $\Past^+(\FlagR{n}\times\Delta^\bullet)$.
The $p$-simplices of this pullback are the pairs $([g_1,\ldots,g_k],g_r)$, which form the simplicial set $\Sing_{\PL}(\Conf_k(\R^n))\times_{\fS_k}\{1,\ldots,k\}$.
For every monotone map $\sigma\colon[p']\to[p]$, the pullback operator $\sigma^*$ sends $([g_1,\ldots,g_k],g_r)$ to $([g_1\circ\abs{\sigma},\ldots,g_k\circ\abs{\sigma}],g_r\circ\abs{\sigma})$, matching the simplicial operators of $\Sing_{\PL}(\Conf_k(\R^n))\times_{\fS_k}\{1,\ldots,k\}$.
Realizing and comparing along the $\fS_k$-equivariant equivalence $f$ of Step~2 via \lk{section*.2525}{Lemma\nobreakspace 21.1.2\null \nobreakspace\textup{{\textup  {(ii)}}\null }} on $\Conf_k(\R^n)\times\{1,\ldots,k\}$ identifies this Kan fibration with the tautological covering $\Conf_k(\R^n)\times_{\fS_k}\{1,\ldots,k\}\to\Conf_k(\R^n)/\fS_k$.
The equivalence of left fibrations in \lk{corollary.20.6.13}{Corollary\nobreakspace 20.6.13\null } therefore proves~\lk{section*.2535}{\textup{{\textup  {(iii)}}\null }}.
\end{proof}

Evaluating the labelled-diagram colimit of \lk{proposition.16.2.1}{Proposition\nobreakspace 16.2.1\null } on $\PastR{n}_{0,\mathrm{pt}}$ identifies the $n$-cells of $\Bdeloop{n}\angles{E}$ with the usual underlying-space configuration formula for the free $\mathbb E_n$-algebra on $E$; the comparison with the enriched model is discussed in \lk{remark.21.1.14}{Remark\nobreakspace 21.1.14\null }.

\needspace{4\baselineskip}
\begin{theorem}[Configurations and free $\mathbb E_n$-algebras]
\label{thm:cdict-free-en}
Let $n\geq1$.
Naturally in $E\in\Spa$, there is an equivalence of spaces
\[
  \Map\bigl(c_n,\Bdeloop{n}\angles{E}\bigr)
  \simeq\coprod_{k\geq0}\Conf_k(\R^n)\mathop{\times}_{\fS_k}E^k.
\]
Under this equivalence, for $n\geq2$, a point $[x_1,\ldots,x_k;e_1,\ldots,e_k]$ of the right-hand side corresponds via $\mathrm{pt}$ (\lk{section*.2533}{Proposition\nobreakspace 21.1.11\null \nobreakspace\textup{{\textup  {(i)}}\null }}) and \lk{proposition.16.2.1}{Proposition\nobreakspace 16.2.1\null } to the point diagram with relative-dimension-$0$ strata $\{x_1\},\ldots,\{x_k\}$ labelled by $e_1,\ldots,e_k\in E$.
\end{theorem}
\begin{proof}[prf:cdict-free-en]
\emph{Step~1: scalar labellings.}
Let $E\in\Spa$ and put $X_E=\Gen(\Bdeloop{n}\angles{E})\in\Cpd_n$ (\lk{notation.21.1.1}{Notation\nobreakspace 21.1.1\null }, \lk{notation.2.6.4}{Notation\nobreakspace 2.6.4\null }).
Then $\Gen_0(X_E)=\{\bullet\}$, $\Gen_j(X_E)=\varnothing$ for $0<j<n$, $\Gen_n(X_E)=E$, and $\Map(\partial c_j,\{\bullet\})\simeq\ast$ because $\{\bullet\}$ is terminal.
By induction on $j$ in \lk{equation.2.1}{Equation\nobreakspace 2.1\null } (\lk{definition.2.1.2}{Definition\nobreakspace 2.1.2\null }), naturally in $Q\in\Mol_n^{\simeq}$ and $E\in\Spa$,
\begin{equation}\label{eq:cdict-scalar-labelling}
  X_E(Q)\simeq
  \left\{\begin{equations*}[l'l][t]
    \Map_{\Spa}(\Gen_n(Q),E) & \text{if }\Gen_j(Q)=\varnothing\text{ for all }0<j<n,\\
    \varnothing & \text{otherwise.}
  \end{equations*}\right.
\end{equation}

\emph{Step~2: the case $n=1$.}
By \lk{corollary.3.3.21}{Corollary\nobreakspace 3.3.21\null } (compare \lk{example.16.1.8}{Example\nobreakspace 16.1.8\null }), $\Mol_1^{\simeq}\simeq\N$ with $\Aut_{\Mol_1}([k])\simeq\ast$.
The molecule $[0]$ has no $1$-generators, and for $k\geq1$ the molecule $[k]$ is the $0$-composite of $k$ copies of the atom $[1]$, so $\#\Gen_1([k])=k$ (\lk{lemma.3.4.2}{Lemma\nobreakspace 3.4.2\null }).
Hence \lk{proposition.16.2.1}{Proposition\nobreakspace 16.2.1\null } and \lk{equation.21.1}{Equation\nobreakspace 21.1\null } give $\Map(c_1,\Bdeloop{1}\angles{E})\simeq\coprod_{k\geq0}E^k$ naturally in $E$.
Since $\Conf_k(\R)$ consists of $k!$ convex chambers permuted freely and transitively by $\fS_k$, $\coprod_{k\geq0}E^k\simeq\coprod_{k\geq0}\Conf_k(\R)\times_{\fS_k}E^k$.

\emph{Step~3: the case $n\geq2$.}
By \lk{proposition.16.2.1}{Proposition\nobreakspace 16.2.1\null }, \lk{equation.21.1}{Equation\nobreakspace 21.1\null }, and \lk{proposition.21.1.11}{Proposition\nobreakspace 21.1.11\null }\lk{section*.2533}{\textup{{\textup  {(i)}}\null }}--\lk{section*.2534}{\textup{{\textup  {(ii)}}\null }}, naturally in $E\in\Spa$,
\[
  \Map\bigl(c_n,\Bdeloop{n}\angles{E}\bigr)
  \simeq\colim_{Q\in\Mol_{n,\mathrm{pt}}^{\simeq}}\Map_{\Spa}\bigl(\Gen_n(Q),E\bigr)
  \simeq\coprod_{k\geq0}\colim_{C\in\Conf_k(\R^n)/\fS_k}\Map_{\Spa}\bigl(\Gen_n(\mol\mathrm{pt}(C)),E\bigr).
\]
By \lk{section*.2535}{Proposition\nobreakspace 21.1.11\null \nobreakspace\textup{{\textup  {(iii)}}\null }}, on the $k$th summand the functor $C\mapsto\Map_{\Spa}(\Gen_n(\mol\mathrm{pt}(C)),E)$ is the pullback along $\Conf_k(\R^n)/\fS_k\to B\fS_k$ of the $\fS_k$-action on $E^k$, whose unstraightening is $(E^k)_{h\fS_k}\to B\fS_k$.
For an ordered configuration, choose pairwise disjoint open balls about its points.
The product of the balls, intersected with $\Conf_k(\R^n)$ and multiplied by $E^k$, is disjoint from every nonidentity permutation translate.
For $k=0$ the group is trivial.
By \lk{proposition.A.1.9}{Proposition\nobreakspace A.1.9\null } and \lk{section*.2525}{Lemma\nobreakspace 21.1.2\null \nobreakspace\textup{{\textup  {(ii)}}\null }} for $M=\Conf_k(\R^n)\times E^k$, with $E$ represented by a topological space, this colimit is naturally equivalent to
\[
  \bigl(\Conf_k(\R^n)/\fS_k\bigr)\mathop{\times}_{B\fS_k}(E^k)_{h\fS_k}
  \simeq\bigl(\Conf_k(\R^n)\times E^k\bigr)_{h\fS_k}
  \simeq\Conf_k(\R^n)\mathop{\times}_{\fS_k}E^k.
  \qedhere
\]
\end{proof}

The next lemma computes the functors out of $\Bdeloop{n}\angles{E}$.
It identifies $\Bdeloop{n}\angles{E}$ with the $n$-fold delooping of the free $\mathbb E_n$-algebra on $E$ in the model of iterated enriched categories (\lk{remark.21.1.14}{Remark\nobreakspace 21.1.14\null }).

\begin{lemma}[Functors out of $\Bdeloop{n}\angles{E}$]
\label{lem:cdict-free-delooping-maps}
Let $r\geq0$, let $D\in\Catn{r}$, and let $y\colon c_0\to D$ be an object of $D$.
Write $\const_y\colon\partial c_r\to c_0\xrightarrow{y}D$ for the constant boundary at $y$ and
\[
  \operatorname{End}^r_D(y)=\fib_{\const_y}\bigl(\Map(c_r,D)\longrightarrow\Map(\partial c_r,D)\bigr)
\]
for the space of $r$-cells of $D$ with this boundary.
\begin{enumerate}[label=\textup{(\roman*)}]
  \item\ilb{item:cdict-free-delooping-maps-corepresentability}
    Let $n\geq1$ and $E\in\Spa$, and point $\Bdeloop{n}\angles{E}$ by its object $\bullet$ (\lk{notation.21.1.1}{Notation\nobreakspace 21.1.1\null }).
    For $D\in\Catn{n}$, there is an equivalence
    \[
      \Map_{(\Catn{n})_{c_0/}}\bigl(\Bdeloop{n}\angles{E},(D,y)\bigr)\;\simeq\;\Map_{\Spa}\bigl(E,\operatorname{End}^n_D(y)\bigr),
    \]
    natural in $E$ and in $(D,y)$.
  \item\ilb{item:cdict-free-delooping-maps-iteration}
    For $r\geq1$, $\operatorname{End}^r_D(y)\simeq\operatorname{End}^{r-1}_{\Hom_D(y,y)}(1_y)$ naturally in $(D,y)$, and $\operatorname{End}^0_D(y)\simeq D$ for $D\in\Catn{0}=\Spa$.
  \item\ilb{item:cdict-free-delooping-maps-cells}
    For $n\geq1$ and $E\in\Spa$, $\operatorname{End}^n_{\Bdeloop{n}\angles{E}}(\bullet)\simeq\Map(c_n,\Bdeloop{n}\angles{E})$.
\end{enumerate}
\end{lemma}
\begin{proof}[prf:cdict-free-delooping-maps]
\emph{Assertion~\lk{section*.2538}{\textup{{\textup  {(i)}}\null }}.}
Map the pushout $\Bdeloop{n}\angles{E}=\{\bullet\}\amalg_{E\times\partial c_n}(E\times c_n)$ (\lk{definition.2.1.1}{Definition\nobreakspace 2.1.1\null }) into $D$ and take the fibre over $y\in\Map(c_0,D)$.
By \lk{lemma.1.1.9}{Lemma\nobreakspace 1.1.9\null }, the result is the fibre of
\[
  \Map_{\Spa}\bigl(E,\Map(c_n,D)\bigr)\longrightarrow\Map_{\Spa}\bigl(E,\Map(\partial c_n,D)\bigr)
\]
over the constant map with value $\const_y$.
Since $\Map_{\Spa}(E,-)$ preserves fibres, this is $\Map_{\Spa}(E,\operatorname{End}^n_D(y))$.

\emph{Assertion~\lk{section*.2539}{\textup{{\textup  {(ii)}}\null }}.}
The case $r=0$ holds because $\partial c_0=\varnothing$.
Let $r\geq1$, and put $M=\Hom_D(y,y)\in\Catn{r-1}$ (\lk{section*.337}{Lemma\nobreakspace 4.1.2\null \nobreakspace\textup{{\textup  {(ii)}}\null }}).
The two endpoints $\partial c_1\to\partial c_r\to c_r$ map both $\Map(c_r,D)$ and $\Map(\partial c_r,D)$ to $\Map(\partial c_1,D)$, and $\const_y$ lies over $(y,y)$.
The fibres over $(y,y)$ are mapping spaces under $\partial c_1$ (\cite[{Corollary~4.6.8.18, \href{https://kerodon.net/tag/02R3}{Tag\nobreakspace 02R3}}]{Lur18}).
Since $(\partial c_r\to c_r)\simeq\Sigma(\partial c_{r-1}\to c_{r-1})$ (\lk{lemma.4.1.5}{Lemma\nobreakspace 4.1.5\null }), the adjunction $\Sigma\dashv\Hom$ (\lk{definition.4.1.3}{Definition\nobreakspace 4.1.3\null }) identifies the map between these fibres with
\[
  \Map(c_{r-1},M)\longrightarrow\Map(\partial c_{r-1},M).
\]
Under $\partial c_1$, the functor $\const_y$ is the composite $\Sigma\partial c_{r-1}\to\Sigma c_0\simeq c_1\xrightarrow{\walkingid}c_0\xrightarrow{y}D$, and the transpose of $y\circ\walkingid$ is the object $1_y$ of $M$.
Hence the transpose of $\const_y$ is the constant boundary at $1_y$, and the fibre over it is $\operatorname{End}^{r-1}_M(1_y)$.

\emph{Assertion~\lk{section*.2540}{\textup{{\textup  {(iii)}}\null }}.}
By \lk{corollary.2.4.1}{Corollary\nobreakspace 2.4.1\null }, $(\Bdeloop{n}\angles{E})_{\leq n-1}\simeq\{\bullet\}$.
Since $\partial c_n\in\Catn{n-1}$, \lk{section*.72}{Lemma\nobreakspace 1.1.29\null \nobreakspace\textup{{\textup  {(iii)}}\null }} gives $\Map(\partial c_n,\Bdeloop{n}\angles{E})\simeq\Map(\partial c_n,\{\bullet\})\simeq\ast$.
\end{proof}

\begin{remark}[Comparison with $\mathbb E_n$-algebras in enriched $\infty$-categories]
\label{rem:cdict-en-delooping}
Let $\Cat_{(\infty,n)}^{\Spa}$ be the iterated enriched model of Gepner--Haugseng \cite[{Definition~6.1.5}]{GH15}, with terminal object $\{\bullet\}$.
The $n$-fold delooping functor
\[
  B^n\colon\Alg^\Sigma_{\mathbb E_n}(\Spa)\hookrightarrow\bigl(\Cat_{(\infty,n)}^{\Spa}\bigr)_{\{\bullet\}/}
\]
is fully faithful and left adjoint to the $n$-fold loop functor $\Omega^n$ \cite[{Theorem~6.3.2 and Corollary~6.3.11}]{GH15}.
The underlying space of $\Omega^n(\cC,x)$ is obtained by passing $n$ times to the enriched endomorphism object at the successive units \cite[{Remark~6.3.16}]{GH15}.

Haugseng's comparison of enriched categories with complete Segal objects \cite[{Theorems~7.5 and~7.18 and Corollary~7.21}]{Hau15}, iterated over the enriching category and combined with \lk{theorem.A.3.6}{Theorem\nobreakspace A.3.6\null }, gives equivalences
\[
  H_r\colon\Cat_{(\infty,r)}^{\Spa}\xrightarrow{\;\simeq\;}\Catn{r}\quad(r\geq0),
  \qquad H_0=\id_{\Spa};
\]
for $r=1$ this is \cite[{Theorem~5.4.6}]{GH15}.
These equivalences preserve endomorphism objects with their units.
To see this, let $\cC$ be a complete enriched category with space of objects $S$ and hom objects $\cC(u,v)$.
The Segal object associated with $\cC$ has $S$ in degree~$0$ and the colimit of $(u,v)\mapsto H_{r-1}(\cC(u,v))$ over $S\times S$ in degree~$1$, and its degeneracy is induced by the units \cite[{Definition~7.10 and Proposition~7.9}]{Hau15}.
The fibre of this colimit over a pair $(u,v)$ is $H_{r-1}(\cC(u,v))$ \cite[{Lemma~7.7}]{Hau15}.
Hence $H_{r-1}$ carries $\cC(x,x)$ with its unit to $\Hom_{H_r\cC}(x,x)$ with $1_x$, naturally in $(\cC,x)$.

By \lk{section*.2539}{Lemma\nobreakspace 21.1.13\null \nobreakspace\textup{{\textup  {(ii)}}\null }}, the underlying space of $\Omega^n(\cC,x)$ is therefore $\operatorname{End}^n_{H_n\cC}(x)$, naturally in $(\cC,x)$.
Composing $\Free_{\mathbb E_n}\dashv U_{\mathbb E_n}$ with $B^n\dashv\Omega^n$ and comparing with \lk{section*.2538}{Lemma\nobreakspace 21.1.13\null \nobreakspace\textup{{\textup  {(i)}}\null }}, we see that $H_nB^n\Free_{\mathbb E_n}(E)$ and $\Bdeloop{n}\angles{E}$ corepresent the same functor $(D,y)\mapsto\Map_{\Spa}(E,\operatorname{End}^n_D(y))$.
Hence
\[
  H_nB^n\Free_{\mathbb E_n}(E)\;\simeq\;\Bdeloop{n}\angles{E}
\]
naturally in $E\in\Spa$.
Since $B^n$ is fully faithful, the underlying space of $\Free_{\mathbb E_n}(E)$ is $\operatorname{End}^n_{\Bdeloop{n}\angles{E}}(\bullet)\simeq\Map(c_n,\Bdeloop{n}\angles{E})$ (\lk{section*.2540}{Lemma\nobreakspace 21.1.13\null \nobreakspace\textup{{\textup  {(iii)}}\null }}), and \lk{theorem.21.1.12}{Theorem\nobreakspace 21.1.12\null } recovers its configuration model $\coprod_{k\geq0}\Conf_k(\R^n)\times_{\fS_k}E^k$ from compact pasting diagrams.
Neither \lk{theorem.21.1.12}{Theorem\nobreakspace 21.1.12\null } nor the results below use this comparison.

In dimension~$2$, compare Heidemann's observation \cite[{Example~4.2.3.7}]{Hei24} that the space of planar $2$-manifold diagrams contains the unordered configuration spaces of points in $\R^2$ as connected components.
\end{remark}

\begin{definition}[Two-scalar computads]
\label{def:pcpd-two-scalar-computads}
For every $d\geq1$, let $Y_d\in\Cpd_d$ be the finite discrete $d$-computad (\lk{definition.2.1.2}{Definition\nobreakspace 2.1.2\null }) with a single $0$-generator $v$, no generators in dimensions $1\leq k<d$, and two $d$-generators $a,b$ attached along $(1^{d-1}_v,1^{d-1}_v)\in\Map(\partial c_d,\Free\{v\})$ (\lk{definition.1.1.22}{Definition\nobreakspace 1.1.22\null }).
\end{definition}

For every $n\geq4$, the $(n-1)$-cell $b\circ_{n-2}a\in\Map(c_{n-1},\Free Y_{n-1})$ has $(n-2)$-boundary $(1^{n-2}_v,1^{n-2}_v)$ (\lk{section*.65}{Proposition\nobreakspace 1.1.28\null \nobreakspace\textup{{\textup  {(iii)}}\null }\nobreakspace\textup{{\textup  {(c)}}\null }}), so $(b\circ_{n-2}a,b\circ_{n-2}a)$ defines a boundary in $\Map(\partial c_n,\Free Y_{n-1})$.

\begin{definition}[A finite discrete non-$0$-truncated computad]
\label{def:pcpd-discrete-non-truncated}
For every $n\geq4$, let $Y_{n-1}\in\Cpd_{n-1}$ be the two-scalar computad of \lk{definition.21.1.15}{Definition\nobreakspace 21.1.15\null }, set $\xi:=b\circ_{n-2}a\in\Map(c_{n-1},\Free Y_{n-1})$, and define the finite discrete $n$-computad $Z_n:=(Y_{n-1},\{g\},\partial_n)\in\Cpd_n$ by attaching a single $n$-generator $g$ along $(\xi,\xi)\in\Map(\partial c_n,\Free Y_{n-1})$.
\end{definition}

\begin{proposition}[The bidegree-$(1,1)$ cell space of $Y_d$ is $S^{d-1}$]
\label{prop:pcpd-two-scalar-spheres}
For every $d\geq1$, let $Y_d\in\Cpd_d$ be the two-scalar $d$-computad of \lk{definition.21.1.15}{Definition\nobreakspace 21.1.15\null }.
Then
\[
  \operatorname{Cell}\bigl(Y_d;1^{d-1}_v,1^{d-1}_v;(1,1)\bigr)\simeq S^{d-1}.
\]
\end{proposition}
\begin{proof}[prf:pcpd-two-scalar-spheres]
For $d=1$, $\Free Y_1$ is the free category on the loops $a,b$, and the two words of bidegree $(1,1)$ are $ab$ and $ba$.
For $d\geq2$, $\Free Y_d\simeq\Bdeloop{d}\angles{\{a,b\}}$ by \lk{notation.21.1.1}{Notation\nobreakspace 21.1.1\null }.
By \lk{theorem.21.1.12}{Theorem\nobreakspace 21.1.12\null }, its $d$-cell space is the space of point diagrams labelled by $a$ and $b$.
Under the labelled-diagram identification of \lk{proposition.16.2.1}{Proposition\nobreakspace 16.2.1\null }, each point is a top generator of the molecule (\lk{section*.2535}{Proposition\nobreakspace 21.1.11\null \nobreakspace\textup{{\textup  {(iii)}}\null }}).
The generator degree counts the occurrences of each label by \lk{lemma.3.4.3}{Lemma\nobreakspace 3.4.3\null } and \lk{section*.186}{Lemma\nobreakspace 2.4.16\null \nobreakspace\textup{{\textup  {(iii)}}\null }}, so the bidegree is preserved under the equivalence.
The bidegree-$(1,1)$ summand is therefore
\[
  \Conf_2(\R^d)\times_{\fS_2}\{(a,b),(b,a)\}
  \simeq\Conf_2(\R^d)\simeq S^{d-1},
\]
where the last equivalence sends an ordered pair to its unit displacement vector.
\end{proof}

\begin{example}[A finite discrete computad that is not $0$-truncated]
\label{ex:pcpd-discrete-not-truncated}
For every $n\geq4$, let $Z_n\in\Cpd_n$ be the finite discrete $n$-computad of \lk{definition.21.1.16}{Definition\nobreakspace 21.1.16\null }.
Then $\Map_{\Cpd_n}(Z_n,Z_n)$ is not discrete; hence $Z_n$ is a finite discrete $n$-computad that is not $0$-truncated.
\end{example}
\begin{proof}[prf:pcpd-discrete-not-truncated]
Let $n\geq4$.
By \lk{section*.184}{Lemma\nobreakspace 2.4.16\null \nobreakspace\textup{{\textup  {(i)}}\null }} and \lk{proposition.21.1.17}{Proposition\nobreakspace 21.1.17\null }, $\xi=b\circ_{n-2}a$ lies in the clopen summand
\[
  \operatorname{Cell}\bigl(Y_{n-1};1^{n-2}_v,1^{n-2}_v;(1,1)\bigr)\simeq S^{n-2}
\]
of $\Map(c_{n-1},\Free Y_{n-1})$.
By \lk{lemma.6.1.7}{Lemma\nobreakspace 6.1.7\null }, $\Map_{\Cpd_{n-1}}(Y_{n-1},Y_{n-1})$ is discrete.
Since $\partial c_{n-1}\in\Catn{n-2}$ and $(Y_{n-1})_{\leq n-2}=\{v\}$, we have
\[
  \Map(\partial c_{n-1},\Free Y_{n-1})\simeq\Map(\partial c_{n-1},\Free\{v\})\simeq\ast
\]
(\lk{corollary.2.4.1}{Corollary\nobreakspace 2.4.1\null }, \lk{section*.72}{Lemma\nobreakspace 1.1.29\null \nobreakspace\textup{{\textup  {(iii)}}\null }}, \lk{section*.74}{Lemma\nobreakspace 1.1.29\null \nobreakspace\textup{{\textup  {(v)}}\null }}).
Hence the boundary mapping space (\lk{section*.57}{Lemma\nobreakspace 1.1.27\null \nobreakspace\textup{{\textup  {(i)}}\null }})
\[
  \Map(\partial c_n,\Free Y_{n-1})
  \simeq\Map(c_{n-1},\Free Y_{n-1})\mathop{\times}_{\Map(\partial c_{n-1},\Free Y_{n-1})}\Map(c_{n-1},\Free Y_{n-1})
\]
contains $S^{n-2}\times S^{n-2}$ as a clopen summand around $(\xi,\xi)$.
In \lk{equation.2.1}{Equation\nobreakspace 2.1\null } (\lk{lemma.2.1.3}{Lemma\nobreakspace 2.1.3\null }) for $\Map_{\Cpd_n}(Z_n,Z_n)$, the fibre over $(\id_{Y_{n-1}},\id_{\{g\}})$ is therefore a clopen union of components satisfying
\[
  \Omega_{(\xi,\xi)}\Map(\partial c_n,\Free Y_{n-1})
  \simeq\Omega_\xi(S^{n-2})\times\Omega_\xi(S^{n-2}).
\]
Since $\pi_{n-3}(\Omega_\xi(S^{n-2})^2)\cong\Z\oplus\Z\neq0$ ($n-3\geq1$), $Z_n$ is not $0$-truncated.
\end{proof}

We now compute the automorphism spaces of composites of walking scalar cells (\lk{definition.3.6.2}{Definition\nobreakspace 3.6.2\null }, \lk{example.3.6.3}{Example\nobreakspace 3.6.3\null }).

\begin{proposition}[Composites of walking scalar cells are configurations]
\label{prop:cdict-scalar-composites}
Let $n\geq2$ and $k\geq0$, and let $\mathsf b_n=\At(\abs{\partial c_n})\in\Mol_n$ be the walking scalar $n$-cell (\lk{definition.3.6.2}{Definition\nobreakspace 3.6.2\null }, \lk{example.3.6.3}{Example\nobreakspace 3.6.3\null }).
\begin{enumerate}[label=\textup{(\roman*)}]
  \item\ilb{item:cdict-scalar-composites-existence}
    Every iterated binary composite of $k$ copies of $\mathsf b_n$, along directions $0\leq i<n$, exists.
  \item\ilb{item:cdict-scalar-composites-faces}
    Let $P\in\Mol_n$ be such a composite if $k\geq1$, and $P=(\walkingid^n)^*c_0$ if $k=0$.
    Then $\partial_i^\epsilon P\simeq(\walkingid^i)^*c_0$ for every $0\leq i<n$ and $\epsilon\in\{-,+\}$, and consequently $\Aut_{\partial\Mol_n}(\partial P)\simeq\ast$.
  \item\ilb{item:cdict-scalar-composites-class}
    The equivalence class of $P$ in $\Mol_n$ depends only on $n$ and $k$.
  \item\ilb{item:cdict-scalar-composites-moduli}
    $B\!\Aut_{\Mol_n}(P)\simeq\Conf_k(\R^n)/\fS_k$.
\end{enumerate}
\end{proposition}
\begin{proof}[prf:cdict-scalar-composites]
\emph{Step~1: faces, boundary automorphisms, and generators of a composite.}
The walking scalar cell has one top generator and no intermediate generators (\lk{example.3.6.3}{Example\nobreakspace 3.6.3\null }, \lk{definition.3.3.1}{Definition\nobreakspace 3.3.1\null }).
Let $a\colon c_n\actto\mathsf b_n$ be its mark.
For every $0\leq i<n$ and $\epsilon\in\{-,+\}$, the composite $a\circ\sigma_i^\epsilon\colon c_i\to\mathsf b_n$ factors through the inert inclusion $\abs{\partial c_n}\inertto\mathsf b_n$ of the profile (\lk{section*.310}{Lemma\nobreakspace 3.4.1\null \nobreakspace\textup{{\textup  {(ii)}}\null }}).
Since $\abs{\partial c_n}$ is a space, the active factor of $a\circ\sigma_i^\epsilon$ is the groupoid completion $c_i\to\abs{c_i}\simeq c_0$ (\lk{section*.106}{Proposition\nobreakspace 1.3.6\null \nobreakspace\textup{{\textup  {(iii)}}\null }}, \lk{section*.55}{Proposition\nobreakspace 1.1.24\null \nobreakspace\textup{{\textup  {(ii)}}\null }}).
Hence every proper face of $\mathsf b_n$ is an iterated identity of $c_0$.
The face formulas of \lk{lemma.3.4.1}{Lemma\nobreakspace 3.4.1\null } preserve these identities under composition.
Hence all the indicated composites exist and satisfy $\partial_i^\epsilon P\simeq(\walkingid^i)^*c_0$ for $0\leq i<n$ and $\epsilon\in\{-,+\}$, proving~\lk{section*.2544}{\textup{{\textup  {(i)}}\null }}.
For every $0\leq i<n$, the automorphism space of $(\walkingid^i)^*c_0$ is contractible by \lk{section*.278}{Theorem\nobreakspace 3.2.3\null \nobreakspace\textup{{\textup  {(iv)}}\null }} and \lk{lemma.3.1.18}{Lemma\nobreakspace 3.1.18\null }.
Hence \lk{proposition.3.5.6}{Proposition\nobreakspace 3.5.6\null } gives $\Aut_{\partial\Mol_n}(\partial P)\simeq\lim_{\Face_n^{\op}}\ast\simeq\ast$, proving~\lk{section*.2545}{\textup{{\textup  {(ii)}}\null }}.
In an $i$-composite, the generator spaces are the pushouts of those of the two factors over their common $i$-face (\lk{section*.277}{Theorem\nobreakspace 3.2.3\null \nobreakspace\textup{{\textup  {(iii)}}\null }}, \lk{lemma.2.1.7}{Lemma\nobreakspace 2.1.7\null }).
The intermediate generator spaces remain empty, and the top generator spaces form a disjoint union, since $i<n$.
Thus a composite of $k$ scalar cells has $k$ top generators; for $k=0$ this is \lk{proposition.3.2.5}{Proposition\nobreakspace 3.2.5\null }.

\emph{Step~2: proofs of~\lk{section*.2546}{\textup{{\textup  {(iii)}}\null }} and~\lk{section*.2547}{\textup{{\textup  {(iv)}}\null }}.}
By Step~1 and \lk{proposition.21.1.11}{Proposition\nobreakspace 21.1.11\null }, $P$ lies in the component of configurations of $k$ points.
By \lk{proposition.21.1.7}{Proposition\nobreakspace 21.1.7\null }, $\Conf_k(\R^n)$ is $(n-2)$-connected.
Hence $\Conf_k(\R^n)/\fS_k$ is path-connected.
Therefore the equivalence class of $P$ depends only on $n$ and $k$, and \lk{proposition.16.1.7}{Proposition\nobreakspace 16.1.7\null } gives $B\!\Aut_{\Mol_n}(P)\simeq\Conf_k(\R^n)/\fS_k$.
\end{proof}

\begin{notation}[Composites of walking scalar cells]
\label{not:cdict-scalar-composites}
For $n\geq2$ and $k\geq1$, write $\mathsf b_n^{\circ k}\in\Mol_n$ for a $k$-fold composite of $\mathsf b_n$; it is unique up to equivalence by \lk{section*.2546}{Proposition\nobreakspace 21.1.19\null \nobreakspace\textup{{\textup  {(iii)}}\null }}.
Put $\mathsf b_n^{\circ0}=(\walkingid^n)^*c_0$.
\end{notation}

\begin{proposition}[Automorphisms of composites of walking scalar cells]
\label{prop:cdict-bubble-braids}
Let $n\geq2$ and $k\geq0$ (\lk{notation.21.1.20}{Notation\nobreakspace 21.1.20\null }).
\begin{enumerate}[label=\textup{(\roman*)}]
  \item\ilb{item:cdict-bubble-braids-automorphisms-braid-groups}
    For $n=2$, $\Aut_{\Mol_2}(\mathsf b_2^{\circ k})\simeq\Br_k$ is the discrete $k$-strand planar braid group; for $n\geq3$, $\pi_0\Aut_{\Mol_n}(\mathsf b_n^{\circ k})\cong\fS_k$.
  \item\ilb{item:cdict-bubble-braids-doubled-projective-space-model}
    $B\!\Aut_{\Mol_n}(\mathsf b_n^{\circ2})\simeq\R P^{n-1}$ and $\Aut_{\Mol_n}(\mathsf b_n^{\circ2})\simeq\Omega\R P^{n-1}$.
\end{enumerate}
\end{proposition}
\begin{proof}[prf:cdict-bubble-braids]
By \lk{section*.2547}{Proposition\nobreakspace 21.1.19\null \nobreakspace\textup{{\textup  {(iv)}}\null }}, we obtain the equivalences
\begin{equations*}[rCl]
  B\!\Aut_{\Mol_n}(\mathsf b_n^{\circ k}) & \simeq & \Conf_k(\R^n)/\fS_k, \\
  \Aut_{\Mol_n}(\mathsf b_n^{\circ k}) & \simeq & \Omega(\Conf_k(\R^n)/\fS_k).
\end{equations*}

\emph{Assertion~\lk{section*.2549}{\textup{{\textup  {(i)}}\null }}.}
\begin{enumerate}[label=\textup{(\alph*)}]
  \item If $k\leq1$, then $\Conf_k(\R^n)/\fS_k\simeq\ast$ and $\Br_k=\fS_k=\{1\}$, so both claims hold.
  \item If $n=2$ and $k\geq2$, then $\Conf_k(\R^2)/\fS_k$ is a $K(\Br_k,1)$ (\lk{proposition.21.1.8}{Proposition\nobreakspace 21.1.8\null }).
  Hence $\Aut_{\Mol_2}(\mathsf b_2^{\circ k})\simeq\Omega K(\Br_k,1)\simeq\Br_k$.
  \item If $n\geq3$ and $k\geq2$, then $\Conf_k(\R^n)\to\Conf_k(\R^n)/\fS_k$ is the universal covering with deck group $\fS_k$ (\lk{proposition.21.1.9}{Proposition\nobreakspace 21.1.9\null }).
  Hence $\pi_0\Aut_{\Mol_n}(\mathsf b_n^{\circ k})\cong\pi_1(\Conf_k(\R^n)/\fS_k)\cong\fS_k$.
\end{enumerate}

\emph{Assertion~\lk{section*.2550}{\textup{{\textup  {(ii)}}\null }}.}
The mutually inverse maps
\[
  (x,y)\longmapsto\bigl((x+y)/2,\norm{y-x}/2,(y-x)/\norm{y-x}\bigr),
  \qquad (m,r,v)\longmapsto(m-rv,m+rv)
\]
identify $\Conf_2(\R^n)$ homeomorphically with $\R^n\times(0,\infty)\times S^{n-1}$.
Exchanging the two points replaces $v$ by $-v$.
Hence $\Conf_2(\R^n)/\fS_2\cong\R^n\times(0,\infty)\times\R P^{n-1}$.
The first two factors are contractible, so $B\!\Aut_{\Mol_n}(\mathsf b_n^{\circ2})\simeq\R P^{n-1}$ and $\Aut_{\Mol_n}(\mathsf b_n^{\circ2})\simeq\Omega\R P^{n-1}$.
\end{proof}

\begin{corollary}[$\Mol_n$ is not a $1$-category]
\label{cor:cdict-mol-not-one-category}
For every $n\geq3$, $\pi_{n-2}\Aut_{\Mol_n}(\mathsf b_n^{\circ2})\cong\Z$; hence this automorphism space is not homotopy discrete and $\Mol_n$ is not equivalent to a $1$-category.
\end{corollary}
\begin{proof}[prf:cdict-mol-not-one-category]
Since $n-1\geq2$, \lk{section*.2550}{Proposition\nobreakspace 21.1.21\null \nobreakspace\textup{{\textup  {(ii)}}\null }} and \lk{section*.2529}{Lemma\nobreakspace 21.1.3\null \nobreakspace\textup{{\textup  {(iii)}}\null }} give the isomorphisms
\[
  \pi_{n-2}\Aut_{\Mol_n}(\mathsf b_n^{\circ2})
  \cong\pi_{n-2}(\Omega\R P^{n-1})
  \cong\pi_{n-1}(\R P^{n-1})
  \cong\pi_{n-1}(S^{n-1})
  \cong\Z.
\]
Because $n-2\geq1$, $\Aut_{\Mol_n}(\mathsf b_n^{\circ2})$ is not homotopy discrete.
Hence $\Mol_n$ is not equivalent to a $1$-category.
\end{proof}

\begin{corollary}[Realization is not a monomorphism on marks of $\mathsf b_n\circ_0\mathsf b_n$]
\label{cor:cdict-two-bubble-fidelity}
For $n\geq3$, let $(Y,q)=\mathsf b_n\circ_0\mathsf b_n\in\Mol_n$, so that $(Y,q)\simeq\mathsf b_n^{\circ2}$ (\lk{notation.21.1.20}{Notation\nobreakspace 21.1.20\null }).
Then the occurrence fibre $\fib_q(\mu_Y)$ (\lk{definition.7.1.21}{Definition\nobreakspace 7.1.21\null }) is noncontractible, and $\rho_n\colon\Mol_n^+\to\Catn{n}$ (\lk{construction.7.1.44}{Construction\nobreakspace 7.1.44\null }) is not a monomorphism on $\Map_{\Mol_n^+}(c_n,Y)$.
\end{corollary}
\begin{proof}[prf:cdict-two-bubble-fidelity]
\emph{Step~1: the identity component of $\Aut_{\Free_n}(Y)$ is $\Omega W$ for $W=S^{n-1}\vee S^{n-1}$.}
By \lk{example.3.6.3}{Example\nobreakspace 3.6.3\null }, \lk{section*.277}{Theorem\nobreakspace 3.2.3\null \nobreakspace\textup{{\textup  {(iii)}}\null }}, and \lk{lemma.2.1.7}{Lemma\nobreakspace 2.1.7\null }, the lower skeleton of $Y$ is the space $W$, with the two spheres joined at the vertex of composition.
After groupoid completion of $\partial c_n$, the attaching maps of the two top generators are the wedge inclusions $i_1,i_2\colon S^{n-1}\to W$.
By the computad mapping-space formula \lk{equation.2.1}{Equation\nobreakspace 2.1\null } (\lk{lemma.2.1.3}{Lemma\nobreakspace 2.1.3\null }) and full faithfulness of $\Spa\to\Cpd_n$ (\lk{lemma.2.1.7}{Lemma\nobreakspace 2.1.7\null }), the endomorphisms of $\Gen(Y)$ fixing its two top generators form the homotopy fibre over $(i_1,i_2)$ of the map
\[
  \Map(W,W)\;\simeq\;\Map(S^{n-1},W)\mathop{\times}_W\Map(S^{n-1},W)\longrightarrow\Map(S^{n-1},W)\times\Map(S^{n-1},W).
\]
This map is the pullback of the diagonal $\Delta\colon W\to W\times W$ along evaluation at the wedge point $\ast\in S^{n-1}$.
Hence its homotopy fibre over $(i_1,i_2)$ is the fibre of $\Delta$ over $(\ast,\ast)$, namely $\Omega W$.
Since $W$ is simply connected, $\Omega W$ is connected; because it contains $\id_{\Gen(Y)}$, every point in this fibre is an equivalence in $\Cpd_n$.
Since the permutation group $\Aut_{\Spa}(\Gen_n(Y))\simeq\fS_2$ of the two top generators is discrete, the fibre $\Omega W$ of $\Aut_{\Cpd_n}(\Gen(Y))\to\Aut_{\Spa}(\Gen_n(Y))$ over $\id_{\Gen_n(Y)}$ is the identity component of $\Aut_{\Cpd_n}(\Gen(Y))$, hence of $\Aut_{\Free_n}(Y)$ by \lk{theorem.2.6.2}{Theorem\nobreakspace 2.6.2\null }.

\emph{Step~2: $\pi_{n-2}(F,q)\neq0$ for the fibre $F$ of $B\!\Aut_{\Mol_n}(Y,q)\to B\!\Aut_{\Free_n}(Y)$ over $Y$.}
By the definition of a marked molecule (\lk{definition.3.1.1}{Definition\nobreakspace 3.1.1\null }), $F$ is the union of components of $\Map(c_n,Y)$ consisting of marks equivalent to $q$ under automorphisms of $Y$.
The homotopy sequence at $q$ contains
\[
  \pi_{n-1}B\!\Aut_{\Mol_n}(Y,q)\longrightarrow
  \pi_{n-1}B\!\Aut_{\Free_n}(Y)\longrightarrow\pi_{n-2}(F,q).
\]
The first group is $\pi_{n-2}\Aut_{\Mol_n}(Y,q)\cong\Z$ by \lk{corollary.21.1.22}{Corollary\nobreakspace 21.1.22\null }.
By Step~1, the middle group is $\pi_{n-1}(W)$.
The two sphere retractions give a surjection $\pi_{n-1}(W)\to\Z^2$, split by the two inclusions since $n-1\geq2$.
A cyclic group does not surject onto $\pi_{n-1}(W)$, so exactness gives $\pi_{n-2}(F,q)\neq0$.

\emph{Step~3: identification of the occurrence and realization fibres.}
In the cartesian square of \lk{proposition.7.1.45}{Proposition\nobreakspace 7.1.45\null }, the evaluation map for $(c_n,\id)$ is the identity, so the fibre of $\rho_n$ at $q$ identifies with $\fib_q(\mu_Y)$.
Combining this with \lk{proposition.7.1.24}{Proposition\nobreakspace 7.1.24\null } gives the equivalences
\[
  \fib_q\bigl(\rho_n\colon\Map_{\Mol_n^+}(c_n,Y)\longrightarrow\Map_{\Catn{n}}(c_n,Y)\bigr)
  \;\simeq\;
  \fib_q(\mu_Y)
  \;\simeq\;
  \Omega_q\Map(c_n,Y).
\]
By Step~2, $\pi_{n-3}(\Omega_q\Map(c_n,Y))\cong\pi_{n-2}(F,q)\neq0$.
Hence $\fib_q(\mu_Y)$ is noncontractible, and $\rho_n$ is not a monomorphism on $\Map_{\Mol_n^+}(c_n,Y)$.
\end{proof}

\section{Moduli with no finite-dimensional model}\label{sec:cdict-infinite-moduli}

In dimension~$3$, the path component $B\!\Aut_{\Mol_3}(\mathsf b_3^{\circ2})$ has the closed surface $\R P^2$ as a model.
For an $m$-molecule $Q$, doubling the identity of $Q$ replaces $X=B\!\Aut_{\Mol_m}(Q)$ by the component of constant loops in the fibrewise free loop space of $X$ over $B\!\Aut_{\partial\Mol_m}(\partial Q)$ (\lk{proposition.21.2.4}{Proposition\nobreakspace 21.2.4\null }).
For $Q=\mathsf b_3^{\circ2}$ this gives $L_0(\R P^2)$ in dimension~$5$, which has no finite-dimensional CW model (\lk{counterexample.21.2.9}{Counterexample\nobreakspace 21.2.9\null }).

\begin{notation}[Free and fibrewise free loop spaces]
\label{not:cdict-free-loops}
For a space $T\in\Spa$, write $L(T)=\Map_{\Spa}(S^1,T)$ for its \emph{free loop space}, and when $T$ is connected write $L_0(T)\subseteq L(T)$ for the path component of constant loops (the \emph{nullhomotopic component}).
For a map $p\colon X\to Z$ in $\Spa$, write $L_Z(X)=X\times_{X\times_Z X}X$ for the self-pullback of the diagonal $\Delta\colon X\to X\times_Z X$, called the \emph{fibrewise free loop space} of $p$.
\end{notation}

\begin{lemma}[Fibrewise free loops as a pullback of free loop spaces]
\label{lem:cdict-fibrewise-free-loops}
For every map $p\colon X\to Z$ in $\Spa$, there is a natural equivalence (\lk{notation.21.2.1}{Notation\nobreakspace 21.2.1\null })
\[
  L_Z(X)\;\simeq\;L(X)\mathop{\times}_{L(Z)}Z.
\]
\end{lemma}
\begin{proof}[prf:cdict-fibrewise-free-loops]
For every space $T\in\Spa$, the pushout $S^1\simeq\ast\amalg_{\ast\amalg\ast}\ast$ gives $L(T)=\Map_{\Spa}(S^1,T)\simeq T\times_{T\times T}T$.
In the $3\times3$ diagram
\[
  \dg{193}{146.33295pt}{41.5658pt}{40.06236pt}
\]
the pullback of the row pullbacks is $L(X)\times_{L(Z)}Z$, and the pullback of the column pullbacks is $X\times_{X\times_Z X}X=L_Z(X)$.
These agree, since pullbacks commute with pullbacks.
\end{proof}

\begin{construction}[Doubling an identity]
\label{con:cdict-doubled-identity}
Let $m\geq0$ and $Q\in\Mol_m$.
The \emph{doubled identity} of $Q$ is the $(m+2)$-atom (\lk{section*.276}{Theorem\nobreakspace 3.2.3\null \nobreakspace\textup{{\textup  {(ii)}}\null }}, \lk{section*.278}{Theorem\nobreakspace 3.2.3\null \nobreakspace\textup{{\textup  {(iv)}}\null }}, \lk{definition.3.3.1}{Definition\nobreakspace 3.3.1\null })
\[
  \operatorname{Dbl}(Q)=\At\bigl(\walkingid^*Q,\walkingid^*Q,\id_{\partial\walkingid^*Q}\bigr)\in\Mol_{m+2}.
\]
\end{construction}

\begin{proposition}[Doubling an identity loops the moduli]
\label{prop:cdict-doubled-atom-free-loops}
Let $m\geq0$ and $Q\in\Mol_m$.
Put $X=B\!\Aut_{\Mol_m}(Q)$ and $Z=B\!\Aut_{\partial\Mol_m}(\partial Q)$, with $Z=\ast$ when $m=0$, and let $p\colon X\to Z$ be the map induced by $\partial\colon\Mol_m^{\simeq}\to\partial\Mol_m^{\simeq}$.
Then $B\!\Aut_{\Mol_{m+2}}(\operatorname{Dbl}(Q))$ (\lk{construction.21.2.3}{Construction\nobreakspace 21.2.3\null }) is equivalent to the component of $L_Z(X)\simeq L(X)\times_{L(Z)}Z$ (\lk{notation.21.2.1}{Notation\nobreakspace 21.2.1\null }, \lk{lemma.21.2.2}{Lemma\nobreakspace 21.2.2\null }) containing the constant loops.
In particular:
\begin{enumerate}[label=\textup{(\roman*)}]
  \item\ilb{item:cdict-doubled-atom-free-loops-loop-model-rigid-boundary}
    if $\Aut_{\partial\Mol_m}(\partial Q)\simeq\ast$, then $B\!\Aut_{\Mol_{m+2}}(\operatorname{Dbl}(Q))\simeq L_0(B\!\Aut_{\Mol_m}(Q))$;
  \item\ilb{item:cdict-doubled-atom-free-loops-automorphism-invariance-atoms}
    if $Q$ is an atom, then
    \[
      B\!\Aut_{\Mol_{m+2}}\bigl(\operatorname{Dbl}(Q)\bigr)\;\simeq\;B\!\Aut_{\Mol_m}(Q),
      \qquad
      \Aut_{\Mol_{m+2}}\bigl(\operatorname{Dbl}(Q)\bigr)\;\simeq\;\Aut_{\Mol_m}(Q).
    \]
\end{enumerate}
\end{proposition}
\begin{proof}[prf:cdict-doubled-atom-free-loops]
By full faithfulness of $\At\colon\partial\Mol_{m+2}\hookrightarrow\Mol_{m+2}$ (\lk{theorem.3.3.3}{Theorem\nobreakspace 3.3.3\null }) and \lk{section*.276}{Theorem\nobreakspace 3.2.3\null \nobreakspace\textup{{\textup  {(ii)}}\null }}, $B\!\Aut_{\Mol_{m+2}}(\operatorname{Dbl}(Q))$ is the path component of $(\walkingid^*Q,\walkingid^*Q,\id_{\partial\walkingid^*Q})$ in $\Mol_{m+1}^{\simeq}\times_{\partial\Mol_{m+1}^{\simeq}}\Mol_{m+1}^{\simeq}$.
Full faithfulness of $\walkingid^*\colon\Mol_m\hookrightarrow\Mol_{m+1}$ (\lk{section*.278}{Theorem\nobreakspace 3.2.3\null \nobreakspace\textup{{\textup  {(iv)}}\null }}) identifies the path component of $\walkingid^*Q$ in $\Mol_{m+1}^{\simeq}$ with $X$.
Since $\partial_m^\pm(\walkingid^*Q)\simeq Q$ (\lk{section*.309}{Lemma\nobreakspace 3.4.1\null \nobreakspace\textup{{\textup  {(i)}}\null }}), profile descent (\lk{section*.276}{Theorem\nobreakspace 3.2.3\null \nobreakspace\textup{{\textup  {(ii)}}\null }}) identifies the component of $\partial(\walkingid^*Q)$ in $\partial\Mol_{m+1}^{\simeq}$ with the basepoint component of $X\times_Z X$.
Under the pushout $\partial c_{m+1}\simeq c_m\amalg_{\partial c_m}c_m$ (\lk{section*.57}{Lemma\nobreakspace 1.1.27\null \nobreakspace\textup{{\textup  {(i)}}\null }}), the restriction of $\walkingid\colon c_{m+1}\to c_m$ is the codiagonal with identity gluing, by the strict globular identities $\walkingid\circ\sigma_m^\pm=\id_{c_m}$ (\lk{section*.64}{Proposition\nobreakspace 1.1.28\null \nobreakspace\textup{{\textup  {(iii)}}\null }\nobreakspace\textup{{\textup  {(b)}}\null }}).
Applying $\Mol$ and profile descent (\lk{lemma.3.1.3}{Lemma\nobreakspace 3.1.3\null }, \lk{lemma.3.1.8}{Lemma\nobreakspace 3.1.8\null }, \lk{section*.276}{Theorem\nobreakspace 3.2.3\null \nobreakspace\textup{{\textup  {(ii)}}\null }}) therefore identifies the restriction of the boundary map on $X$ with the diagonal $\Delta\colon X\to X\times_Z X$ together with its canonical coherence over $Z$.
Since $X$ is connected, $\Delta(X)$ lies in the basepoint component, so the pullback of the two copies of $\Delta$ over that component agrees with the pullback $L_Z(X)=X\times_{X\times_Z X}X$.
Hence $B\!\Aut_{\Mol_{m+2}}(\operatorname{Dbl}(Q))$ is equivalent to the component of $L_Z(X)$ containing the constant loops, and \lk{lemma.21.2.2}{Lemma\nobreakspace 21.2.2\null } gives $L_Z(X)\simeq L(X)\times_{L(Z)}Z$.

\emph{Assertion~\lk{section*.2555}{\textup{{\textup  {(i)}}\null }}.}
If $Z\simeq\ast$, then $L_Z(X)\simeq L(X)$, whose component of constant loops is $L_0(X)$.

\emph{Assertion~\lk{section*.2556}{\textup{{\textup  {(ii)}}\null }}.}
If $Q$ is an atom, then full faithfulness of $\At$ (\lk{theorem.3.3.3}{Theorem\nobreakspace 3.3.3\null }) makes $p\colon X\xrightarrow{\simeq}Z$ an equivalence.
Hence $\Delta\colon X\xrightarrow{\simeq}X\times_Z X$ is an equivalence, and $X\times_{X\times_Z X}X\simeq X$.
\end{proof}

\begin{definition}[The doubled two-scalar molecule]
\label{def:cdict-doubled-two-scalar}
For every $n\geq5$, the \emph{doubled two-scalar $n$-molecule} (\lk{construction.21.2.3}{Construction\nobreakspace 21.2.3\null }, \lk{section*.278}{Theorem\nobreakspace 3.2.3\null \nobreakspace\textup{{\textup  {(iv)}}\null }}, \lk{notation.21.1.20}{Notation\nobreakspace 21.1.20\null }) is the $n$-molecule
\[
  \mathsf a_n=(\walkingid^{n-5})^*\operatorname{Dbl}(\mathsf b_3^{\circ2})\in\Mol_n.
\]
\end{definition}

\begin{theorem}[The CW structure on a covering space {\cite[{Theorem~IV.8.10}]{Bre93}}]
\label{src:cdict-covering-lifted-cw}
Let $p\colon\widetilde K\to K$ be a covering map with $K$ a connected CW complex and $\widetilde K$ connected.
The lifts to $\widetilde K$ of the characteristic maps of $K$ give a CW structure on $\widetilde K$.
\end{theorem}

\begin{lemma}[Pulling back the antipodal covering to a CW complex]
\label{lem:cdict-covering-cw}
Let $d\geq1$, let $q\colon S^{d-1}\to\R P^{d-1}$ be the antipodal quotient (\lk{lemma.21.1.3}{Lemma\nobreakspace 21.1.3\null }), let $K$ be an $N$-dimensional CW complex ($N\geq0$), and let $g\colon K\to\R P^{d-1}$ be a continuous map.
Then the strict topological pullback $\widetilde K=K\times_{\R P^{d-1}}S^{d-1}$ admits the structure of an $N$-dimensional CW complex; in particular, $H_r(\widetilde K;\Z)=0$ for every $r>N$.
\end{lemma}
\begin{proof}[prf:cdict-covering-cw]
The strict pullback $\widetilde K\to K$ is a two-sheeted covering by \lk{section*.2527}{Lemma\nobreakspace 21.1.3\null \nobreakspace\textup{{\textup  {(i)}}\null }}.
Let $\widetilde C$ be a component of $\widetilde K$, lying over the component $C$ of $K$.
Since $K$ is locally path-connected, $\widetilde C$ is open in $\widetilde K$ and $\widetilde C\to C$ is a covering.
By \lk{theorem.21.2.6}{Theorem\nobreakspace 21.2.6\null }, the lifts of the characteristic maps of $C$ give a CW structure on $\widetilde C$.
Together, these structures make $\widetilde K$ a CW complex in which every cell of $K$ has two lifts of the same dimension, so $\dim\widetilde K=N$.
Then $H_r(\widetilde K;\Z)=0$ for $r>N$ by \lk{proposition.A.10.4}{Proposition\nobreakspace A.10.4\null }.
\end{proof}

\begingroup 
\nn{}

\begin{proposition}[{Ordinary homology of the free loop space of the two-sphere, \cite[{Theorem~2(2)}]{CJY03}}]
\label{src:strata-sphere-loops}
For a closed oriented $n$-manifold $M$, the grading in \cite[{Theorem~2}]{CJY03} is $\mathbb H_j(LM)=H_{j+n}(LM;\Z)$.
For $M=S^2$, Theorem~2(2) identifies this ring with
\[
  \bigl(\Lambda[b]\otimes\Z[a,v]\bigr)/(a^2,ab,2av),\qquad |v|=2.
\]
The quotient $a=b=0$ is $\Z[v]$, so $v^m$ is nonzero in ordinary degree $2m+2$ for every $m\geq0$.
\end{proposition}
\endgroup 

\begin{counterexample}[Moduli with no finite-dimensional CW model]
\label{cex:cdict-infinite-dimensional-moduli}
For every $n\geq5$, let $\mathsf a_n\in\Mol_n$ be the doubled two-scalar $n$-molecule (\lk{definition.21.2.5}{Definition\nobreakspace 21.2.5\null }).
The path component of $\PastR{n}_0$ corresponding to $\mathsf a_n$ is equivalent to the nullhomotopic component $L_0(\R P^2)$ (\lk{notation.21.2.1}{Notation\nobreakspace 21.2.1\null }).
It does not have the homotopy type of a finite-dimensional CW complex.
\end{counterexample}
\begin{proof}[prf:cdict-infinite-dimensional-moduli]
\emph{Step~1: the component of $\mathsf a_n$ is $L_0(\R P^2)$.}
Write $Q_3=\mathsf b_3^{\circ2}\in\Mol_3$ and $\mathsf a_5=\operatorname{Dbl}(Q_3)$, so that $\mathsf a_n=(\walkingid^{n-5})^*\mathsf a_5$.
By full faithfulness of $(\walkingid^{n-5})^*$ (\lk{section*.278}{Theorem\nobreakspace 3.2.3\null \nobreakspace\textup{{\textup  {(iv)}}\null }}) and \lk{proposition.16.1.7}{Proposition\nobreakspace 16.1.7\null }, the path component of $\mathsf a_n$ in $\PastR{n}_0$ is $B\!\Aut_{\Mol_5}(\mathsf a_5)$.
We have $B\!\Aut_{\Mol_3}(Q_3)\simeq\R P^2$ (\lk{section*.2550}{Proposition\nobreakspace 21.1.21\null \nobreakspace\textup{{\textup  {(ii)}}\null }}) and $\Aut_{\partial\Mol_3}(\partial Q_3)\simeq\ast$ (\lk{section*.2545}{Proposition\nobreakspace 21.1.19\null \nobreakspace\textup{{\textup  {(ii)}}\null }}).
Hence \lk{section*.2555}{Proposition\nobreakspace 21.2.4\null \nobreakspace\textup{{\textup  {(i)}}\null }} gives $B\!\Aut_{\Mol_5}(\mathsf a_5)\simeq L_0(\R P^2)$.

\emph{Step~2: $LS^2$ is the pullback of the two-sheeted fibration $q\colon S^2\to\R P^2$ along $\ev_1\colon L_0(\R P^2)\to\R P^2$.}
Let $q\colon S^2\to\R P^2$ be the antipodal quotient map (\lk{lemma.21.1.3}{Lemma\nobreakspace 21.1.3\null }).
Since $S^2$ is simply connected, $Lq(LS^2)\subseteq L_0(\R P^2)$, which gives the commutative square
\[
  \dg{194}{112.66875pt}{27.0596pt}{28.43005pt}
\]
in $\Spa$.
Let $x_0\in S^2$.
The left vertical fibre over $x_0$ is $\Omega_{x_0}S^2$.
A based loop is freely nullhomotopic if and only if its class in $\pi_1(\R P^2,q(x_0))$ is the identity element, so the right vertical fibre over $q(x_0)$ is the basepoint component $\Omega_0\R P^2$.
Since $S^2$ is simply connected, $\Omega_{x_0}S^2$ is connected, and for every $r\geq1$ the map $\pi_r(\Omega q)\cong\pi_{r+1}(q)$ is an isomorphism by \lk{section*.2529}{Lemma\nobreakspace 21.1.3\null \nobreakspace\textup{{\textup  {(iii)}}\null }}.
Hence $\Omega q\colon\Omega_{x_0}S^2\xrightarrow{\simeq}\Omega_0\R P^2$ is an equivalence.
Since $S^2$ is connected, the square is cartesian in $\Spa$.
Hence $LS^2$ is equivalent in $\Spa$ to the pullback of the two-sheeted fibration $q$ along $\ev_1\colon L_0(\R P^2)\to\R P^2$.

\emph{Step~3: $L_0(\R P^2)$ admits no finite-dimensional CW model.}
Suppose for contradiction that $L_0(\R P^2)$ has the homotopy type of an $N$-dimensional CW complex $K$ for some integer $N\geq0$.
Because $\Sing\R P^2$ is a Kan complex, the composite $K\xrightarrow{\simeq}L_0(\R P^2)\xrightarrow{\ev_1}\R P^2$ in $\Spa$ is presented by a simplicial map $h\colon\Sing K\to\Sing\R P^2$.
The counit $\varepsilon_K\colon\abs{\Sing K}\to K$ is a weak homotopy equivalence (\lk{proposition.A.9.9}{Proposition\nobreakspace A.9.9\null }) between CW complexes, so it has a homotopy inverse $s$ by Whitehead's theorem.
The continuous map
\[
  g=\varepsilon_{\R P^2}\circ\abs{h}\circ s\colon K\longrightarrow\R P^2
\]
represents the composite in $\Spa$, because $g\circ\varepsilon_K\simeq\varepsilon_{\R P^2}\circ\abs{h}$ and both counits are weak equivalences.
Let $\widetilde K=K\times_{\R P^2}S^2$ be the strict topological pullback of $q$ along $g$.
By \lk{section*.2528}{Lemma\nobreakspace 21.1.3\null \nobreakspace\textup{{\textup  {(ii)}}\null }} and Step~2, the strict pullback square is cartesian in $\Spa$, so $\widetilde K\simeq LS^2$ in $\Spa$.
By \lk{lemma.21.2.7}{Lemma\nobreakspace 21.2.7\null }, $\widetilde K$ admits the structure of an $N$-dimensional CW complex, so $H_r(\widetilde K;\Z)=0$ for every $r>N$.
On the other hand, since $\widetilde K\simeq LS^2$ in $\Spa$, we have $H_{2m+2}(\widetilde K;\Z)\cong H_{2m+2}(LS^2;\Z)\neq0$ for every $m\geq0$ by \lk{proposition.21.2.8}{Proposition\nobreakspace 21.2.8\null }.
Choosing $m\geq0$ with $2m+2>N$ yields a contradiction.
\end{proof}

\begin{remark}[Four-dimensional doubled-identity atoms]
\label{rem:cdict-four-dimensional-atoms}
By \lk{section*.2556}{Proposition\nobreakspace 21.2.4\null \nobreakspace\textup{{\textup  {(ii)}}\null }}, doubling an atom leaves its moduli unchanged.
For $k\geq0$ and $Q_2=\mathsf b_2^{\circ k}\in\Mol_2$ (\lk{notation.21.1.20}{Notation\nobreakspace 21.1.20\null }), \lk{section*.2545}{Proposition\nobreakspace 21.1.19\null \nobreakspace\textup{{\textup  {(ii)}}\null }} gives $\Aut_{\partial\Mol_2}(\partial Q_2)\simeq\ast$, so the doubled identity $\operatorname{Dbl}(Q_2)\in\Mol_4$ has moduli $L_0(B\!\Aut_{\Mol_2}(Q_2))\simeq L_0(K(\Br_k,1))$ (\lk{section*.2555}{Proposition\nobreakspace 21.2.4\null \nobreakspace\textup{{\textup  {(i)}}\null }}, \lk{section*.2549}{Proposition\nobreakspace 21.1.21\null \nobreakspace\textup{{\textup  {(i)}}\null }}).
For every discrete group $G$, the fibre of $\ev_1\colon L_0(K(G,1))\to K(G,1)$ over the basepoint is the basepoint component $\Omega_0 K(G,1)\simeq\ast$ of $G$, so $\ev_1$ is an equivalence $L_0(K(G,1))\xrightarrow{\simeq}K(G,1)$; hence $L_0(K(\Br_k,1))\simeq K(\Br_k,1)$.
It is realized by the finite-dimensional $2k$-manifold $\Conf_k(\R^2)/\fS_k$.
The composite $Q_3=\mathsf b_3^{\circ2}$ instead has the non-aspherical component $B\!\Aut_{\Mol_3}(Q_3)\simeq\R P^2$, which gives the example of \lk{counterexample.21.2.9}{Counterexample\nobreakspace 21.2.9\null } in dimension~$5$.
\end{remark}

\begin{question}[Four-dimensional moduli spaces]
\label{question:cdict-four-dimensional-moduli}
Does every path component of $\PastR{4}_0$, that is, $B\!\Aut_{\Mol_4}(P)$ for every $P\in\Mol_4$, have the homotopy type of a finite-dimensional CW complex?
\end{question}

\endgroup 
\begingroup 
\nn{}

\chapter{Spatial coarsenings as localizations}\label{chap:unival-coarsening}

A spatial coarsening $A\to X$ of compact pasting diagrams erases some of the strata of~$A$.
Its coarsening cylinder is a compact pasting family.
Hence the cylinder defines an active morphism from the molecule of $A$ to the molecule of $X$ (\lk{corollary.22.1.2}{Corollary\nobreakspace 22.1.2\null }).
The realization of this morphism exhibits the localization at the set $S(A,X)$ of erased strata (\lk{definition.22.1.3}{Definition\nobreakspace 22.1.3\null }, \lk{theorem.22.1.10}{Theorem\nobreakspace 22.1.10\null }):
\[
  \rho_n(A)\bigl[S(A,X)^{-1}\bigr]\xrightarrow{\;\simeq\;}\rho_n(X).
\]
Convex geometry supplies examples of pasting diagrams: every flag-transverse partition of $\R^n$ into convex polyhedra is flagged-stratified (\lk{theorem.22.2.2}{Theorem\nobreakspace 22.2.2\null }).
If such a partition is finite and has translation-invariant ends, then it is a compact pasting diagram whose generator spaces are finite and discrete (\lk{corollary.22.2.3}{Corollary\nobreakspace 22.2.3\null }).
Conversely, every compact pasting diagram is connected by a path to a spatial coarsening of such a partition (\lk{theorem.22.3.10}{Theorem\nobreakspace 22.3.10\null }).
Every molecule is therefore a localization of a molecule with finite discrete generator spaces.
Hence the Localization Formula for Univalent Completion (\lk{theorem.10.7.3}{Theorem\nobreakspace 10.7.3\null }) holds at every molecule (\lk{corollary.22.3.11}{Corollary\nobreakspace 22.3.11\null }).

The last section uses the tameness results of \lk{chapter.24}{Chapter\nobreakspace 24\null }, whose proofs do not depend on this chapter.
This chapter relies on \lk{section.A.1}{Section\nobreakspace A.1\null } and \lk{section.A.11}{Section\nobreakspace A.11\null } of the literature appendix.

\section{Coarsening localization}\label{sec:unival-coarsening}

This section proves that coarsening cylinders localize at the erased strata (\lk{theorem.22.1.10}{Theorem\nobreakspace 22.1.10\null }).
A slicing tree cuts a diagram into pieces of two kinds.
A piece without $0$-dimensional strata comes from dimension $n-1$.
A geometric atom is determined by its boundary, which is glued from pieces of the first kind.

\begin{notation}[Invariants of compact pasting diagrams]
\label{not:unival-diagram-invariants}
For $A\in\Past(\FlagR{n})$, we write $\rho_n(A):=\rho_n(\mol A)\in\Free_n$, $\Gen_k(A):=\Gen_k(\mol A)$, and $\Gen_{>0}(A):=\coprod_{k=1}^n\Gen_k(A)$.
\end{notation}

\begin{corollary}[Coarsening cylinders are compact pasting families]
\label{cor:unival-coarsening-pasting}
For every $n\geq0$ and every spatial coarsening $A\to X$ in $\Past(\FlagR{n})$ (\lk{definition.11.4.10}{Definition\nobreakspace 11.4.10\null }), the coarsening cylinder $H:=\Cyl(A\to X)$ over $[0,1]\cong\DSt{1}$ belongs to $\Past(\FlagR{n}\times\DSt{1})$, with $e_0^*H=A$ and $e_1^*H=X$, and $\mol(H)\colon\mol(A)\actto\mol(X)$ is an active morphism in $\Mol_n$.
\end{corollary}
\begin{proof}[prf:unival-coarsening-pasting]
For $n=0$, $\Cyl(\ast\to\ast)=\DSt{1}\in\Past(\FlagR{0}\times\DSt{1})$.
For $n\geq1$, identify $\DSt{1}\cong[0,1]$ with $\Row_0^1=\{0\}$ and $\Row_1^1=(0,1]$ (\lk{definition.11.4.4}{Definition\nobreakspace 11.4.4\null }, \lk{lemma.11.4.7}{Lemma\nobreakspace 11.4.7\null }).
By \lk{theorem.11.4.11}{Theorem\nobreakspace 11.4.11\null }, $H\in\PLStrat$ projects as a morphism of $\PLStrat$ onto $\DSt{1}$.
Open-skeleton submersion (\lk{section*.1471}{Proposition\nobreakspace 13.4.48\null \nobreakspace\textup{{\textup  {(i)}}\null }}) holds on $\Row_0^1$, since $H_{\{0\}}\cong A$, and on $\Row_1^1$, since $H_{(0,1]}=X\times(0,1]$.
If $R_A,R_X>0$ are end radii of $A,X$, then $\max(R_A,R_X)$ is an end radius of $H$ (\lk{definition.13.6.2}{Definition\nobreakspace 13.6.2\null }).
Hence $H\in\Past(\FlagR{n}\times\DSt{1})$, and \lk{theorem.15.4.2}{Theorem\nobreakspace 15.4.2\null } makes $\mol(H)\colon\mol(A)\actto\mol(X)$ an active morphism in $\Mol_n$.
\end{proof}

\begin{definition}[Erased strata]
\label{def:unival-erased-strata}
Let $A\to X$ be a spatial coarsening in $\Past(\FlagR{n})$ (\lk{definition.11.4.10}{Definition\nobreakspace 11.4.10\null }).
For $1\leq k\leq n$, let $S_k(A,X)\subseteq\Str_k(A)$ be the union of the codimension-$k$ strata $\sigma$ of $A$ whose containing stratum $\tau_\sigma$ of $X$ satisfies $\dim\tau_\sigma>\dim\sigma$.
Via $\Str_k(A)\simeq\Gen_k(A)$ (\lk{corollary.20.6.13}{Corollary\nobreakspace 20.6.13\null }), we regard $S_k(A,X)$ as a union of path components of $\Gen_k(A)$.
Set $S(A,X):=\coprod_{k=1}^n S_k(A,X)$, and identify $\pi_0S(A,X)\subseteq\coprod_{k=1}^n\pi_0\Str_k(A)\cong\pi_0\Gen_{>0}(A)$ with the set of erased strata.
\end{definition}

\begin{lemma}[Vertex-free coarsenings reduce to the lower face]
\label{lem:unival-vertex-free-coarsening}
Let $n\geq1$, and let $A'\to X'$ be a spatial coarsening in $\Past(\FlagR{n})$ such that $\widehat{A'}\in\Norm_{n,0,0}^{\geq1}$ (\lk{definition.13.8.7}{Definition\nobreakspace 13.8.7\null }, \lk{theorem.13.8.11}{Theorem\nobreakspace 13.8.11\null }).
Then
\[
  \mol\Cyl(A'\longrightarrow X')\;\simeq\;\walkingid^*\mol\Cyl(\partial_{n-1}^-A'\longrightarrow\partial_{n-1}^-X')
  \qquad\text{in }\Fun([1],\Mol_n)^{\simeq},
\]
and this equivalence induces a bijection $\pi_0S(A',X')\cong\pi_0S(\partial_{n-1}^-A',\partial_{n-1}^-X')$ (\lk{definition.22.1.3}{Definition\nobreakspace 22.1.3\null }).
\end{lemma}
\begin{proof}[prf:unival-vertex-free-coarsening]
Let $H':=\Cyl(A'\to X')$ (\lk{corollary.22.1.2}{Corollary\nobreakspace 22.1.2\null }).
Since $X'$ coarsens $A'$, its normal model satisfies $\widehat{H'}\in\Norm_{n,1,0}^{\geq1}$ (\lk{theorem.13.8.11}{Theorem\nobreakspace 13.8.11\null }).
By \lk{lemma.14.3.9}{Lemma\nobreakspace 14.3.9\null }\lk{section*.1657}{\textup{{\textup  {(i)}}\null }}--\lk{section*.1658}{\textup{{\textup  {(ii)}}\null }}, the minimum deformation $\operatorname{MinDef}(\widehat{H'})\in\Norm_{n,1}^{\geq1}([-1,1]_s)$ connects $\widehat{H'}$ to the inflated family
\[
  \operatorname{Infl}_n\bigl(\partial_{\{n\}}^-\widehat{H'}\bigr)
  =\Cyl\bigl(\widehat{\partial_{n-1}^-A'}\longrightarrow\widehat{\partial_{n-1}^-X'}\bigr)\times[-1,1]_{\mathrm{st}}.
\]
By \lk{section*.2039}{Proposition\nobreakspace 16.1.11\null \nobreakspace\textup{{\textup  {(ii)}}\null }}, this yields the equivalence $\mol(H')\simeq\walkingid^*\mol(\partial_{n-1}^-H')$.
External splitting (\lk{section*.1556}{Proposition\nobreakspace 13.10.1\null \nobreakspace\textup{{\textup  {(i)}}\null }}) preserves row dimensions and cross-row frontier incidences.
Hence by \lk{section*.2486}{Proposition\nobreakspace 20.5.5\null \nobreakspace\textup{{\textup  {(iii)}}\null }}, \lk{corollary.20.6.13}{Corollary\nobreakspace 20.6.13\null }, and \lk{section*.2496}{Lemma\nobreakspace 20.6.5\null \nobreakspace\textup{{\textup  {(ii)}}\null }}, this equivalence induces a bijection $\pi_0S(A',X')\cong\pi_0S(\partial_{n-1}^-A',\partial_{n-1}^-X')$.
\end{proof}

We cut a coarsening cylinder along a hyperplane near which both rows are products.

\needspace{8\baselineskip}
\begin{lemma}[Cutting a coarsening cylinder]
\label{lem:unival-coarsening-cut}
Let $n\geq1$, let $A\to X$ be a spatial coarsening in $\Past(\FlagR{n})$, and let $1\leq i\leq n$.
Let $(t,\varepsilon)$ be a strong transverse cut of both $A$ and $X$ in direction $x_i$ (\lk{definition.19.8.1}{Definition\nobreakspace 19.8.1\null }), with slab diagrams $A_0,X_0$ and half-space diagrams $A_\pm,X_\pm$ (\lk{definition.19.8.5}{Definition\nobreakspace 19.8.5\null }).
\begin{enumerate}[label=\textup{(\roman*)}]
  \item\ilb{item:unival-coarsening-cut-pieces} For every $\bullet\in\{0,-,+\}$, $A_\bullet\to X_\bullet$ is a spatial coarsening, and $A_0$ has no $0$-dimensional stratum.
  \item\ilb{item:unival-coarsening-cut-pushout} The box zooms (\lk{definition.17.4.2}{Definition\nobreakspace 17.4.2\null }) induce an equivalence in $\Fun([1],\Catn{n})$
  \[
    \begin{aligned}
      &\rho_n\bigl(\mol\Cyl(A_-\to X_-)\bigr)
      \mathop{\amalg}_{\rho_n(\mol\Cyl(A_0\to X_0))}
      \rho_n\bigl(\mol\Cyl(A_+\to X_+)\bigr)\\
      &\qquad\xrightarrow{\simeq}
      \rho_n\bigl(\mol\Cyl(A\to X)\bigr).
    \end{aligned}
  \]
  \item\ilb{item:unival-coarsening-cut-strata} For every $\bullet\in\{0,-,+\}$, $\pi_0S(A_\bullet,X_\bullet)$ is the preimage of $\pi_0S(A,X)$ under the map $\pi_0\Gen_{>0}(A_\bullet)\to\pi_0\Gen_{>0}(A)$ induced by the box zoom $A_\bullet\inertto A$ (\lk{definition.22.1.3}{Definition\nobreakspace 22.1.3\null }).
  Every element of $\pi_0\Gen_{>0}(A)$ lies in the image of $\pi_0\Gen_{>0}(A_-)$ or of $\pi_0\Gen_{>0}(A_+)$.
\end{enumerate}
\end{lemma}
\begin{proof}[prf:unival-coarsening-cut]
Put $H:=\Cyl(A\to X)$, let $R>0$ be a common end radius of $A$ and $X$, and let $B_0,B_\pm\boxin D_M$ be the boxes of \lk{construction.19.8.2}{Construction\nobreakspace 19.8.2\null }.
The rows of $H$ are $A$ and $X\times(0,1]$ (\lk{definition.11.4.10}{Definition\nobreakspace 11.4.10\null }), so $(t,\varepsilon)$ is a strong transverse cut of every fibre of $H$, and the boxes are collared in $H$ (\lk{section*.2390}{Lemma\nobreakspace 19.8.3\null \nobreakspace\textup{{\textup  {(i)}}\null }}).

\emph{Assertion~\lk{section*.2562}{\textup{{\textup  {(i)}}\null }}.}
Let $B$ be one of the boxes $B_0,B_-,B_+$, and put $H_B:=\operatorname{ext}(H\|_B)$.
Outward continuation is a component pullback along a homeomorphism from $\R^n$ onto $\operatorname{int}(B)$ (\lk{construction.17.1.12}{Construction\nobreakspace 17.1.12\null }, \lk{construction.13.8.12}{Construction\nobreakspace 13.8.12\null }), and component pullbacks preserve refinement.
Hence $A_B\to X_B$ is a spatial coarsening and $H_B=\Cyl(A_B\to X_B)$.
For $B=B_0$ the image of this homeomorphism lies in the slab $\{\abs{x_i-t}<\varepsilon\}$, so $A_0$ is invariant under translation in $x_i$ and has no $0$-dimensional stratum.

\emph{Assertion~\lk{section*.2563}{\textup{{\textup  {(ii)}}\null }}.}
By \lk{section*.2395}{Lemma\nobreakspace 19.8.6\null \nobreakspace\textup{{\textup  {(ii)}}\null }}, the box zooms and the cylinders $H_{B_0},H_{B_-},H_{B_+},H$ form a commuting cube in $\PastR[+]{n}$ whose inert faces are the cut cocones of $A$ and $X$.
The equivalence $\mol$ sends these cut cocones to binary composite cocones (\lk{section*.2402}{Lemma\nobreakspace 19.8.9\null \nobreakspace\textup{{\textup  {(i)}}\null }}), and $\rho_n$ sends binary composite cocones to pushout squares (\lk{construction.7.4.1}{Construction\nobreakspace 7.4.1\null }, \lk{construction.7.1.44}{Construction\nobreakspace 7.1.44\null }, \lk{section*.277}{Theorem\nobreakspace 3.2.3\null \nobreakspace\textup{{\textup  {(iii)}}\null }}).

\emph{Assertion~\lk{section*.2564}{\textup{{\textup  {(iii)}}\null }}.}
Let $B$ be as above.
Choose $\eta\in(0,1)$ so small that $C:=B^{+\eta/2}$ lies in $\operatorname{int}(D_M)$, is collared in $A$ and in $X$ with width $\eta$, and has all side lengths larger than $4\eta$.
Let $\chi:=\chi_{C,\eta}\colon\R^n\xrightarrow{\cong}\operatorname{int}(C)$ be the box chart of \lk{construction.19.5.6}{Construction\nobreakspace 19.5.6\null }.
For $Y\in\{A,X\}$ we have $\chi^*Y=Y_B$ (\lk{section*.2373}{Lemma\nobreakspace 19.5.7\null \nobreakspace\textup{{\textup  {(ii)}}\null }}).
The chart $\chi$ is the identity on a neighbourhood of $B$ containing collars of the faces of $B$ (\lk{section*.2372}{Lemma\nobreakspace 19.5.7\null \nobreakspace\textup{{\textup  {(i)}}\null }}, \lk{section*.2373}{Lemma\nobreakspace 19.5.7\null \nobreakspace\textup{{\textup  {(ii)}}\null }}), and its median zoom $\Med_\chi$ fixes this neighbourhood (\lk{lemma.18.3.6}{Lemma\nobreakspace 18.3.6\null }).
Hence $Z(\chi,\Med_\chi)\colon Y_B\to Y$ is the box zoom (\lk{section*.2370}{Proposition\nobreakspace 19.5.5\null \nobreakspace\textup{{\textup  {(ii)}}\null }}).
By \lk{section*.2488}{Corollary\nobreakspace 20.5.6\null \nobreakspace\textup{{\textup  {(i)}}\null }} and \lk{corollary.20.6.13}{Corollary\nobreakspace 20.6.13\null }, the map that the box zoom induces on components of generators sends a stratum $\sigma$ of $Y_B$ to the stratum of $Y$ containing $\chi(\sigma)$.
These two strata have the same dimension, because $\chi(\sigma)$ is open in the second.

Let $\sigma$ be a stratum of $A_B$ contained in the stratum $\tau$ of $X_B$, and let $\sigma'$ and $\tau'$ be the strata of $A$ and $X$ containing $\chi(\sigma)$ and $\chi(\tau)$.
Then $\sigma'\subseteq\tau'$, $\dim\sigma'=\dim\sigma$, and $\dim\tau'=\dim\tau$.
Hence $\sigma$ is erased if and only if $\sigma'$ is erased.

By end invariance, every stratum of $A$ meets $(-(M-1),M-1)^n=\operatorname{int}(B_-)\cup\operatorname{int}(B_+)$.
The charts for $B_-$ and $B_+$ are the identity on these interiors, so every stratum of $A$ contains the image of a stratum of $A_-$ or of $A_+$.
\end{proof}

A cut far out in an end produces the faces of a coarsening cylinder.

\needspace{8\baselineskip}
\begin{lemma}[Faces of a coarsening cylinder]
\label{lem:unival-coarsening-faces}
Let $n\geq1$, let $A\to X$ be a spatial coarsening in $\Past(\FlagR{n})$, and let $p\colon c_n\actto\rho_n(A)$ and $q\colon c_n\actto\rho_n(X)$ be the marks of $\mol A$ and $\mol X$.
Let $0\leq j<n$ and $\epsilon\in\{-,+\}$.
Then there exists a spatial coarsening $A'\to X'$ in $\Past(\FlagR{n})$ such that:
\begin{enumerate}[label=\textup{(\roman*)}]
  \item\ilb{item:unival-coarsening-faces-functor} $A'$ has no $0$-dimensional stratum, and $\rho_n(\mol\Cyl(A'\to X'))$ is the functor $\Supp(p\sigma_j^\epsilon)\to\Supp(q\sigma_j^\epsilon)$ induced by $\rho_n(\mol\Cyl(A\to X))$ (\lk{definition.3.1.10}{Definition\nobreakspace 3.1.10\null }, \lk{lemma.1.3.3}{Lemma\nobreakspace 1.3.3\null });
  \item\ilb{item:unival-coarsening-faces-strata} $\pi_0S(A',X')$ is the preimage of $\pi_0S(A,X)$ under the map $\pi_0\Gen_{>0}(A')\to\pi_0\Gen_{>0}(A)$ induced by the inclusion $\Supp(p\sigma_j^\epsilon)\inertto\rho_n(A)$.
\end{enumerate}
\end{lemma}
\begin{proof}[prf:unival-coarsening-faces]
Let $R>0$ be a common end radius of $A$ and $X$, and put $t:=\epsilon(R+2)$.
The slab $\{\abs{x_{j+1}-t}<1\}$ lies in the end $\{\epsilon x_{j+1}>R\}$, so $(t,1)$ is a strong transverse cut of $A$ and $X$ in direction $x_{j+1}$.
Let $A'\to X'$ be the slab coarsening $A_0\to X_0$ of \lk{lemma.22.1.5}{Lemma\nobreakspace 22.1.5\null }.
By \lk{section*.2562}{Lemma\nobreakspace 22.1.5\null \nobreakspace\textup{{\textup  {(i)}}\null }}, $A'$ has no $0$-dimensional stratum.

\emph{Step~1: the slab zoom is the face inclusion.}
Let $B$ be the lower half-box $B_-$ if $\epsilon=+$, and the upper half-box $B_+$ if $\epsilon=-$ (\lk{construction.19.8.2}{Construction\nobreakspace 19.8.2\null }).
One endpoint of its interval in direction $x_{j+1}$ is $\epsilon(R+\tfrac52)$, and all other endpoints of its intervals are $\pm(M-1)$ with $M-1>R$.
Every facet of $B$ thus lies in an end of $A$ and $X$.
The collar stretches of the outward continuation from $B$ move points only within these ends (\lk{construction.17.1.12}{Construction\nobreakspace 17.1.12\null }, \lk{section*.2068}{Lemma\nobreakspace 17.1.13\null \nobreakspace\textup{{\textup  {(i)}}\null }}), so $Y_B=Y$ for $Y\in\{A,X\}$.
The box zoom $Y_B\inertto Y$ is the identity by \lk{section*.2370}{Proposition\nobreakspace 19.5.5\null \nobreakspace\textup{{\textup  {(ii)}}\null }} for the chart $\id_{\R^n}$ and the constant zoom parameter $\id_{\R^n}$.
The slab zoom $Y_0\inertto Y$ is therefore the arrow $Y_0\inertto Y_B$ of the cut cocone.
By \lk{section*.2402}{Lemma\nobreakspace 19.8.9\null \nobreakspace\textup{{\textup  {(i)}}\null }}, $\mol$ sends this arrow to the $j$-target inclusion of $\mol Y$ if $\epsilon=+$, and to its $j$-source inclusion if $\epsilon=-$.
Its realizations for $Y=A$ and $Y=X$ are the support inclusions $\Supp(p\sigma_j^\epsilon)\inertto\rho_n(A)$ and $\Supp(q\sigma_j^\epsilon)\inertto\rho_n(X)$ (\lk{construction.7.4.1}{Construction\nobreakspace 7.4.1\null }, \lk{construction.7.1.44}{Construction\nobreakspace 7.1.44\null }).
This proves assertion~\lk{section*.2567}{\textup{{\textup  {(ii)}}\null }} by \lk{section*.2564}{Lemma\nobreakspace 22.1.5\null \nobreakspace\textup{{\textup  {(iii)}}\null }}.

\emph{Step~2: the slab cylinder is the face functor.}
By \lk{section*.2563}{Lemma\nobreakspace 22.1.5\null \nobreakspace\textup{{\textup  {(ii)}}\null }}, the square
\[
  \dg{195}{166.93149pt}{32.1649pt}{31.61934pt}
\]
commutes.
Its upper arrow is the active part of the composite $\Supp(p\sigma_j^\epsilon)\to\rho_n(X)$, and so is the functor induced by $\rho_n(\mol\Cyl(A\to X))$.
The two agree by uniqueness of active--inert factorizations (\lk{section*.88}{Proposition\nobreakspace 1.2.15\null \nobreakspace\textup{{\textup  {(vi)}}\null }}).
\end{proof}

The root of a slicing tree becomes a strong transverse cut after a deformation of the coarsening cylinder.

\needspace{8\baselineskip}
\begin{lemma}[Cutting at the root of a slicing tree]
\label{lem:unival-coarsening-root-cut}
Let $n\geq1$, and let $A\to X$ be a spatial coarsening in $\Past(\FlagR{n})$.
Let $T$ be a complete transverse binary slicing tree for $\widehat A$ with root separator $(D^n,i,b)$ (\lk{definition.14.7.5}{Definition\nobreakspace 14.7.5\null }, \lk{definition.14.8.1}{Definition\nobreakspace 14.8.1\null }), and put $t:=\varrho^{-1}(b)$ (\lk{notation.13.6.7}{Notation\nobreakspace 13.6.7\null }).
Then there exist a spatial coarsening $A_1\to X_1$ in $\Past(\FlagR{n})$ and $\varepsilon>0$ such that:
\begin{enumerate}[label=\textup{(\roman*)}]
  \item\ilb{item:unival-coarsening-root-cut-equivalence} there is an equivalence $\mol\Cyl(A\to X)\simeq\mol\Cyl(A_1\to X_1)$ in $\Fun([1],\Mol_n)^{\simeq}$ that identifies $\pi_0S(A,X)$ with $\pi_0S(A_1,X_1)$;
  \item\ilb{item:unival-coarsening-root-cut-strong} $(t,\varepsilon)$ is a strong transverse cut of $A_1$ and $X_1$ in direction $x_i$;
  \item\ilb{item:unival-coarsening-root-cut-trees} the normal models of the half-space diagrams $A_{1,-}$ and $A_{1,+}$ of this cut admit complete transverse binary slicing trees with fewer internal nodes than~$T$.
\end{enumerate}
\end{lemma}
\begin{proof}[prf:unival-coarsening-root-cut]
Put $H:=\Cyl(A\to X)$.

\emph{Step~1: a deformation of $H$ makes the root separator strong.}
The normal model $\widehat H\in\Norm_{n,1,0}$ (\lk{theorem.13.8.11}{Theorem\nobreakspace 13.8.11\null }) is obtained from $H$ by sampling the ends (\lk{construction.13.8.5}{Construction\nobreakspace 13.8.5\null }).
On every open face of $D^n$ its rows are thus products, and the row over $0$ refines the row over $(0,1]$.
A row-preserving rescaling of the directed coordinate pulls $\widehat H$ back to itself.
By \lk{lemma.14.8.29}{Lemma\nobreakspace 14.8.29\null }, every separator of $T$ is therefore transverse on the directed family $\widehat H$.
Apply \lk{proposition.14.8.30}{Proposition\nobreakspace 14.8.30\null } to $\widehat H$ and the slicing partition presented by $T$, with $\Gamma=\Delta^0$, cutoff $1$, and $Z_{\mathrm{forb}}=\varnothing$.
This gives $\mathcal F\in\Norm_{n,1}([0,1])$ with $\mathcal F|_{s=0}=\widehat H$ such that the root separator of $T$ is strong for $\mathcal F|_{s=1}$ (\lk{section*.1865}{Proposition\nobreakspace 14.8.30\null \nobreakspace\textup{{\textup  {(i)}}\null }}, \lk{section*.1869}{Proposition\nobreakspace 14.8.30\null \nobreakspace\textup{{\textup  {(v)}}\null }}).
The family $\mathcal F$ is a pullback along maps of $D^n$ that do not depend on the directed coordinate (\lk{construction.14.8.26}{Construction\nobreakspace 14.8.26\null }), so it preserves products on rows and refinement.
Hence $\operatorname{int}(\mathcal F|_{s=1})=\Cyl(A_1\to X_1)$ for a spatial coarsening $A_1\to X_1$.

The isotopy of \lk{section*.1866}{Proposition\nobreakspace 14.8.30\null \nobreakspace\textup{{\textup  {(ii)}}\null }} restricts to a stratified PL isomorphism $\widehat A\xrightarrow{\cong}\widehat{A_1}$ that maps every node of $T$ and every separator of $T$ onto itself.
It preserves closed skeleta, so $T$ is transverse for $\widehat{A_1}$.
By \lk{section*.1868}{Proposition\nobreakspace 14.8.30\null \nobreakspace\textup{{\textup  {(iv)}}\null }}, $T$ is complete for $\widehat{A_1}$.

\emph{Step~2: assertion~\lk{section*.2569}{\textup{{\textup  {(i)}}\null }}.}
The path $\operatorname{int}(\mathcal F)$ in $\PastR{n}_1$ gives the equivalence of arrows (\lk{corollary.13.9.4}{Corollary\nobreakspace 13.9.4\null }, \lk{section*.2029}{Theorem\nobreakspace 15.4.2\null \nobreakspace\textup{{\textup  {(ii)}}\null }}).
An external splitting of $\operatorname{int}(\mathcal F)$ that is the identity over $s=0$ (\lk{section*.1557}{Proposition\nobreakspace 13.10.1\null \nobreakspace\textup{{\textup  {(ii)}}\null }}) preserves the dimensions of strata in each row and the frontier relations between the rows.
For a stratum $\sigma$ of $A$, the stratum of $X$ containing $\sigma$ is the least stratum $\tau$ of $X$ with $\sigma\subseteq\overline\tau$ (\lk{section*.1297}{Proposition\nobreakspace 11.2.31\null \nobreakspace\textup{{\textup  {(ii)}}\null }}).
Hence a stratum of $A$ is erased if and only if its image under the splitting is erased.
Over the row $\{0\}$, the splitting induces the transport on components of generators (\lk{section*.2486}{Proposition\nobreakspace 20.5.5\null \nobreakspace\textup{{\textup  {(iii)}}\null }}, \lk{corollary.20.6.13}{Corollary\nobreakspace 20.6.13\null }), so the equivalence of arrows identifies $\pi_0S(A,X)$ with $\pi_0S(A_1,X_1)$.

\emph{Step~3: assertion~\lk{section*.2570}{\textup{{\textup  {(ii)}}\null }}.}
The root separator is $D^n\cap\{u_i=b\}$ and is strong for $\mathcal F|_{s=1}$.
By \lk{definition.14.8.14}{Definition\nobreakspace 14.8.14\null }, both rows are products in the direction $u_i$ near it.
In the coordinates $x=\varrho^{-n}(u)$ this gives $\varepsilon>0$ such that $(t,\varepsilon)$ is a strong transverse cut of $A_1$ and $X_1$.

\emph{Step~4: assertion~\lk{section*.2571}{\textup{{\textup  {(iii)}}\null }}.}
Put $D_-:=D^n\cap\{u_i\leq b\}$ and $D_+:=D^n\cap\{u_i\geq b\}$, and choose $a>0$ with $[b-a,b+a]\subset\varrho((t-\varepsilon,t+\varepsilon))$.
Let $\sigma_\pm\colon D^n\xrightarrow{\cong}D_\pm$ be the PL homeomorphisms that change only the coordinate $u_i$, as follows:
\begin{enumerate}[label=\textup{(\arabic*)}]
  \item $\sigma_-$ is the identity for $u_i\leq b-a$ and maps $[b-a,1]$ affinely onto $[b-a,b]$;
  \item $\sigma_+$ is the identity for $u_i\geq b+a$ and maps $[-1,b+a]$ affinely onto $[b,b+a]$.
\end{enumerate}
We claim that
\begin{equation}\label{eq:unival-coarsening-root-cut-halves}
  \widehat{A_{1,\pm}}=\sigma_\pm^*\bigl(\widehat{A_1}\|_{D_\pm}\bigr).
\end{equation}
Over the interior of $D^n$, the left side corresponds under $\varrho^n$ to the component pullback of $A_1$ along a coordinatewise collar stretch $d_\pm\colon\R^n\xrightarrow{\cong}\operatorname{int}(B_\pm)$ (\lk{construction.17.1.12}{Construction\nobreakspace 17.1.12\null }), and the right side to the component pullback of $A_1$ along $e_\pm:=\varrho^{-n}\circ\sigma_\pm\circ\varrho^n$.
The continuation does not depend on the collar width (\lk{section*.2068}{Lemma\nobreakspace 17.1.13\null \nobreakspace\textup{{\textup  {(i)}}\null }}), so we may choose it small.
Wherever a coordinate of $d_\pm(x)$ differs from that of $e_\pm(x)$, both lie in the same end of $A_1$, or both lie in $(t-\varepsilon,t+\varepsilon)$ and the coordinate is the $i$-th.
Changing one coordinate at a time, we see that $d_\pm(x)$ and $e_\pm(x)$ lie in the same stratum of $A_1$ for every $x\in\R^n$.
This proves \lk{equation.22.1}{Equation\nobreakspace 22.1\null } over the interior.
Over an open face of $D^n$, both sides sample the fixed coordinates in the ends of $A_1$ or in the slab of the cut (\lk{construction.13.8.5}{Construction\nobreakspace 13.8.5\null }), and the comparison of the free coordinates is the one over the interior.

Let $T_\pm$ be the subtree of $T$ with root $D_\pm$.
By \lk{equation.22.1}{Equation\nobreakspace 22.1\null }, for every node $V$ of $T_\pm$ the map $\sigma_\pm$ restricts to a face-preserving stratified PL isomorphism
\[
  \widehat{A_{1,\pm}}\|_{\sigma_\pm^{-1}(V)}\xrightarrow{\;\cong\;}\widehat{A_1}\|_V.
\]
Hence $\sigma_\pm^{-1}(T_\pm)$ is a transverse binary slicing tree for $\widehat{A_{1,\pm}}$.
Its leaves are vertex-free or intrinsic normal cones, because those of $T$ are (\lk{lemma.14.7.18}{Lemma\nobreakspace 14.7.18\null }).
It has fewer internal nodes than $T$, because it omits the root.
\end{proof}

It remains to understand geometric atoms.
A coarsening of a geometric atom is an identity extension of an atom, and the counit of \lk{theorem.3.3.3}{Theorem\nobreakspace 3.3.3\null } at an identity extension is a localization at one generator.

\begin{lemma}[Coarsenings of geometric atoms are identity-extended atoms]
\label{lem:unival-atom-coarsening}
Let $n\geq1$, let $A'\in\Past(\FlagR{n})$ be a geometric $n$-atom (\lk{definition.14.7.2}{Definition\nobreakspace 14.7.2\null }) with unique $0$-stratum $\{o_A\}$, and let $A'\to X'$ be a spatial coarsening in $\Past(\FlagR{n})$.
Let $\tau_o$ be the stratum of $X'$ containing $o_A$, let $c\in\{0,\dots,n\}$ be its codimension, and put $r:=n-c$.
Then there exists a $c$-atom $U\in\Mol_c$ such that
\[
  \mol(X')\;\simeq\;(\walkingid^r)^*U.
\]
\end{lemma}
\begin{proof}[prf:unival-atom-coarsening]
Because $A'$ is a geometric $n$-atom, its normal model $\widehat{A'}\in\Norm_{n,0,0}$ is an intrinsic normal cone on $D^n$ with unique spatial-interior $0$-stratum $\{o\}$, where $o:=\varrho^n(o_A)$ (\lk{section*.1785}{Theorem\nobreakspace 14.7.19\null \nobreakspace\textup{{\textup  {(iii)}}\null }}, \lk{theorem.13.8.11}{Theorem\nobreakspace 13.8.11\null }).
By the implication \lk{section*.1781}{\textup{{\textup  {(i)}}\null }\nobreakspace \textup{{\textup  {(a)}}\null }}$\Rightarrow$\lk{section*.1782}{\textup{{\textup  {(i)}}\null }\nobreakspace \textup{{\textup  {(b)}}\null }} of \lk{theorem.14.7.19}{Theorem\nobreakspace 14.7.19\null }, $o$ lies in the closure of every spatial-interior stratum of $\widehat{A'}$.
Let $\widehat{\tau}_o=\varrho^n(\tau_o)$ be the spatial-interior stratum of $\widehat{X'}\in\Norm_{n,0,0}$ containing $o$, of dimension $r=n-c$.
Because $\widehat{X'}$ coarsens $\widehat{A'}$, for every spatial-interior stratum $\tau$ of $\widehat{X'}$ we have $o\in\overline\tau$.
By \lk{section*.1297}{Proposition\nobreakspace 11.2.31\null \nobreakspace\textup{{\textup  {(ii)}}\null }}, every spatial-interior stratum $\tau$ of $\widehat{X'}$ satisfies $\dim\tau\geq\dim\widehat{\tau}_o=r$, with strict inequality whenever $\tau\neq\widehat{\tau}_o$.
Hence $\widehat{X'}\in\Norm_{n,0,0}^{\geq r}$ (\lk{definition.13.8.7}{Definition\nobreakspace 13.8.7\null }), and $\widehat{\tau}_o$ is the unique spatial-interior stratum of $\widehat{X'}$ of dimension~$r$.

We distinguish the two ranges of $c$:
\begin{enumerate}[label=\textup{(\alph*)}]
  \item \emph{Case $c=0$ ($r=n$).}
  Here $\widehat{\tau}_o=\mathring D^n$ is the unique spatial-interior stratum of $\widehat{X'}$, so $X'=\GlobeR{0}{n}$ and $\mol(X')\simeq(\walkingid^n)^*c_0$ with the $0$-atom $U:=c_0\in\Mol_0$ (\lk{proposition.16.1.12}{Proposition\nobreakspace 16.1.12\null }).
  \item \emph{Case $1\leq c\leq n$ ($0\leq r\leq n-1$).}
  Applying \lk{lemma.14.3.9}{Lemma\nobreakspace 14.3.9\null }\lk{section*.1657}{\textup{{\textup  {(i)}}\null }}--\lk{section*.1658}{\textup{{\textup  {(ii)}}\null }} $r$ times (zero times when $c=n$) connects $\widehat{X'}$ by $r$ paths in $\Norm_{n,0}^{\geq r}([-1,1])$ to $\operatorname{Infl}^r(E_c)=E_c\times[-1,1]_{\mathrm{st}}^r$ (\lk{corollary.14.3.11}{Corollary\nobreakspace 14.3.11\null }), where $E_c\in\Norm_{c,0,0}$ (with $E_c=\widehat{X'}$ when $c=n$).
  Composing the $r$ face-preserving stratified PL isomorphisms supplied by external splitting (\lk{section*.1556}{Proposition\nobreakspace 13.10.1\null \nobreakspace\textup{{\textup  {(i)}}\null }}) produces a face-preserving stratified PL isomorphism $\Phi\colon\widehat{X'}\xrightarrow{\cong}E_c\times[-1,1]_{\mathrm{st}}^r$.
  Every spatial-interior stratum of $E_c\times[-1,1]_{\mathrm{st}}^r$ has the form $\sigma\times(-1,1)^r$ of dimension $\dim\sigma+r$.
  Because $\Phi$ preserves spatial-interior strata, dimensions, and closures, $\Phi(\widehat{\tau}_o)=\{o_E\}\times(-1,1)^r$ for a unique spatial-interior $0$-stratum $\{o_E\}$ of $E_c$.
  For every spatial-interior stratum $\sigma$ of $E_c$, we have $\{o_E\}\times(-1,1)^r\subseteq\overline{\sigma\times(-1,1)^r}=\overline\sigma\times[-1,1]^r$, so $o_E\in\overline\sigma$.
  By \lk{theorem.14.7.19}{Theorem\nobreakspace 14.7.19\null } (on $D^c$ with trivial slicing tree) and \lk{section*.1785}{Theorem\nobreakspace 14.7.19\null \nobreakspace\textup{{\textup  {(iii)}}\null }}, $\operatorname{int}(E_c)\in\Past(\FlagR{c})$ is a geometric $c$-atom.
  It is connected in $\PastR{c}_0$ to the cone on its boundary (\lk{theorem.14.9.14}{Theorem\nobreakspace 14.9.14\null }, \lk{section*.2026}{Theorem\nobreakspace 15.3.18\null \nobreakspace\textup{{\textup  {(ii)}}\null }}), so $U:=\mol(\operatorname{int}(E_c))\in\Mol_c$ is a $c$-atom (\lk{section*.2434}{Theorem\nobreakspace 20.2.5\null \nobreakspace\textup{{\textup  {(i)}}\null }}).
  Because $\varrho^n=\varrho^c\times\varrho^r$ (\lk{notation.13.6.7}{Notation\nobreakspace 13.6.7\null }), the $r$ paths in $\Norm_{n,0}$ connect $X'$ to $\operatorname{int}(E_c)\times\R^r$ in $\PastR{n}_0$ (\lk{corollary.13.9.4}{Corollary\nobreakspace 13.9.4\null }), which gives $\mol(X')\simeq(\walkingid^r)^*U$ (\lk{section*.2039}{Proposition\nobreakspace 16.1.11\null \nobreakspace\textup{{\textup  {(ii)}}\null }}). \qedhere
\end{enumerate}
\end{proof}

\begin{lemma}[Collapsing the top cell of an identity-extended atom]
\label{lem:unival-iterated-boundary-loc}
Let $c\geq0$, let $U\in\Mol_c$ be a $c$-atom (\lk{definition.3.3.1}{Definition\nobreakspace 3.3.1\null }), let $r\geq1$, and put $n:=c+r$.
Let $o\in\Gen_n(\At(\partial((\walkingid^r)^*U)))$ be the unique degree-$n$ generator (\lk{definition.3.3.1}{Definition\nobreakspace 3.3.1\null }).
The counit $\varepsilon_{(\walkingid^r)^*U}\colon\At(\partial((\walkingid^r)^*U))\to(\walkingid^r)^*U$ (\lk{theorem.3.3.3}{Theorem\nobreakspace 3.3.3\null }) exhibits the localization at $o$ (\lk{definition.10.2.2}{Definition\nobreakspace 10.2.2\null }):
\[
  \At\bigl(\partial((\walkingid^r)^*U)\bigr)[o^{-1}]\xrightarrow{\;\simeq\;} U \qquad\text{in }\Catn{n}.
\]
\end{lemma}
\begin{proof}[prf:unival-iterated-boundary-loc]
Let $b\colon\partial c_c\actto B$ be the profile with $U\simeq\At(B)$, and let $F_b=B\amalg_{\partial c_c}\Sigma^c(-)$ be its relative suspension for $p=0$ (\lk{lemma.10.4.8}{Lemma\nobreakspace 10.4.8\null }).
Put $V:=(\walkingid^r)^*U\in\Mol_n$ and $I:=(\walkingid^r)^*c_0\in\Mol_r$.
The underlying category of $I$ is $c_0$, and $\partial I=(\partial c_r\actto\mathbb S^{r-1})$ (\lk{section*.1192}{Lemma\nobreakspace 10.4.7\null \nobreakspace\textup{{\textup  {(i)}}\null }}, for the $0$-atom $c_0$).
Write $o_I$ for the unique degree-$r$ generator of $\At(\partial I)=\mathbb S^{r-1}\amalg_{\partial c_r}c_r$.

\emph{Step~1: $\varepsilon_V$ is the functor $F_b(\varepsilon_I)$, and $o$ is the image of $o_I$.}
By \lk{section*.1197}{Lemma\nobreakspace 10.4.8\null \nobreakspace\textup{{\textup  {(iii)}}\null }}, $V\simeq F_b(I)$ in $\Mol_n$.
By \lk{section*.1192}{Lemma\nobreakspace 10.4.7\null \nobreakspace\textup{{\textup  {(i)}}\null }}, the inclusion $\partial_{\mathrm{cat}}(V)\inertto V$ is $F_b(\mathbb S^{r-1}\to c_0)$ (\lk{notation.10.4.1}{Notation\nobreakspace 10.4.1\null }).
The functor $F_b(\partial c_r\actto\mathbb S^{r-1})$ is active (\lk{section*.1195}{Lemma\nobreakspace 10.4.8\null \nobreakspace\textup{{\textup  {(i)}}\null }}), and its composite with this inclusion is the restriction of the mark of $V$ to $\partial c_n$.
Hence $\partial V\simeq F_b(\partial I)$ in $\partial\Mol_n$, by uniqueness of active--inert factorizations (\lk{section*.88}{Proposition\nobreakspace 1.2.15\null \nobreakspace\textup{{\textup  {(vi)}}\null }}).
Since $F_b$ carries the attachment of an $r$-cell to the attachment of an $n$-cell (\lk{section*.1188}{Lemma\nobreakspace 10.4.6\null \nobreakspace\textup{{\textup  {(i)}}\null }}), we obtain $\At(\partial V)\simeq F_b(\At(\partial I))$.
Under this equivalence $o$ is the image of $o_I$.
Both $\varepsilon_V$ and $F_b(\varepsilon_I)$ are given by the inclusion of $\partial_{\mathrm{cat}}(V)$ and the mark of $V$, so they agree.

\emph{Step~2: $\varepsilon_I$ induces an equivalence $\At(\partial I)[o_I^{-1}]\xrightarrow{\simeq}c_0$.}
The space $\mathbb S^{r-1}$ has no positive-dimensional generators, so $o_I$ is the only positive-dimensional generator of the $r$-molecule $\At(\partial I)$.
By \lk{lemma.10.2.5}{Lemma\nobreakspace 10.2.5\null }, $\At(\partial I)[o_I^{-1}]\simeq c_0$.
Since $c_0$ is terminal (\lk{section*.74}{Lemma\nobreakspace 1.1.29\null \nobreakspace\textup{{\textup  {(v)}}\null }}), $\varepsilon_I$ induces this equivalence.

\emph{Step~3: $\varepsilon_V$ exhibits the localization at $o$.}
The functor $F_b$ carries the collapse of $o_I$ to the collapse of $o$ (\lk{section*.1189}{Lemma\nobreakspace 10.4.6\null \nobreakspace\textup{{\textup  {(ii)}}\null }}).
With Steps~1 and~2, this gives the equivalences
\[
  \At(\partial V)[o^{-1}]
  \;\simeq\;
  F_b\bigl(\At(\partial I)[o_I^{-1}]\bigr)
  \xrightarrow{\;\simeq\;}
  F_b(c_0)\simeq U,
\]
and their composite is induced by $\varepsilon_V$.
\end{proof}

\needspace{7\baselineskip}
\begin{theorem}[Coarsening localization]
\label{thm:unival-coarsening-localization}
Let $n\geq0$ and let $A\to X$ be a spatial coarsening in $\Past(\FlagR{n})$.
The functor $\rho_n(\mol\Cyl(A\to X))\colon\rho_n(A)\to\rho_n(X)$ (\lk{corollary.22.1.2}{Corollary\nobreakspace 22.1.2\null }) exhibits the localization at the erased strata (\lk{definition.22.1.3}{Definition\nobreakspace 22.1.3\null }):
\[
  \rho_n(A)\bigl[S(A,X)^{-1}\bigr]\xrightarrow{\;\simeq\;}\rho_n(X) \qquad\text{in }\Catn{n}.
\]
\end{theorem}
\begin{proof}[prf:unival-coarsening-localization]
Put $H:=\Cyl(A\to X)$ and $f:=\rho_n(\mol H)\colon\rho_n(A)\to\rho_n(X)$.
We induct on $n$.
For $n=0$, $f$ is the identity of $c_0$ and $S(A,X)=\varnothing$.
Let $n\geq1$, and assume the theorem in dimension $n-1$.

\emph{Step~1: the theorem holds if $A$ has no $0$-dimensional stratum.}
In this case $\widehat A\in\Norm_{n,0,0}^{\geq1}$ (\lk{theorem.13.8.11}{Theorem\nobreakspace 13.8.11\null }).
By \lk{lemma.22.1.4}{Lemma\nobreakspace 22.1.4\null }, $\mol H$ is the image under $\walkingid^*$ of the arrow of the coarsening $\partial_{n-1}^-A\to\partial_{n-1}^-X$, and the erased strata of $A\to X$ are those of this lower coarsening.
On underlying categories, $\walkingid^*$ is the inclusion $\Catn{n-1}\hookrightarrow\Catn{n}$ (\lk{section*.278}{Theorem\nobreakspace 3.2.3\null \nobreakspace\textup{{\textup  {(iv)}}\null }}).
This inclusion preserves colimits, globes, and identity collapses (\lk{lemma.1.1.29}{Lemma\nobreakspace 1.1.29\null }\lk{section*.70}{\textup{{\textup  {(i)}}\null }}--\lk{section*.71}{\textup{{\textup  {(ii)}}\null }}), and hence localizations (\lk{definition.10.2.2}{Definition\nobreakspace 10.2.2\null }).
The claim follows from the induction hypothesis.

\emph{Step~2: we may assume that $\widehat A$ is an intrinsic normal cone.}
Choose a complete transverse binary slicing tree $T$ for $\widehat A$ (\lk{section*.1799}{Lemma\nobreakspace 14.8.5\null \nobreakspace\textup{{\textup  {(i)}}\null }}), and induct on its number of internal nodes.
If $T$ has no internal node, then $\widehat A$ is vertex-free or an intrinsic normal cone (\lk{definition.14.8.1}{Definition\nobreakspace 14.8.1\null }), and Step~1 treats the first case.
If $T$ has a root separator, then \lk{lemma.22.1.7}{Lemma\nobreakspace 22.1.7\null } allows us to replace $A\to X$ by a spatial coarsening with a strong transverse cut of both diagrams whose half-space diagrams $A_\pm$ have complete transverse trees with fewer internal nodes.
The theorem holds for $A_0\to X_0$ by Step~1 and \lk{section*.2562}{Lemma\nobreakspace 22.1.5\null \nobreakspace\textup{{\textup  {(i)}}\null }}, and for $A_\pm\to X_\pm$ by the induction on internal nodes.
By \lk{section*.2564}{Lemma\nobreakspace 22.1.5\null \nobreakspace\textup{{\textup  {(iii)}}\null }}, the erased generators of $A_0$ map to erased generators of $A_-$ and $A_+$, and the erased generators of $A$ are the images of those of $A_-$ and $A_+$.
Hence \lk{lemma.10.2.4}{Lemma\nobreakspace 10.2.4\null } and \lk{section*.2563}{Lemma\nobreakspace 22.1.5\null \nobreakspace\textup{{\textup  {(ii)}}\null }} show that $f$ induces the equivalence
\[
  \rho_n(A)\bigl[S(A,X)^{-1}\bigr]
  \;\simeq\;
  \rho_n(A_-)\bigl[S(A_-,X_-)^{-1}\bigr]
  \mathop{\amalg}_{\rho_n(A_0)[S(A_0,X_0)^{-1}]}
  \rho_n(A_+)\bigl[S(A_+,X_+)^{-1}\bigr]
  \xrightarrow{\;\simeq\;}
  \rho_n(X).
\]

\emph{Step~3: on the boundary of the atom, $f$ exhibits the localization at the erased strata.}
Let $\widehat A$ be an intrinsic normal cone.
Then $A$ is a geometric $n$-atom (\lk{section*.1785}{Theorem\nobreakspace 14.7.19\null \nobreakspace\textup{{\textup  {(iii)}}\null }}), and $\mol A$ is an $n$-atom by \lk{lemma.22.1.8}{Lemma\nobreakspace 22.1.8\null } for the identity coarsening $A\to A$.
Let $p$ and $q$ be the marks of $\mol A$ and $\mol X$.
For $0\leq k\leq n$, let
\[
  f_k\colon P_k:=\Supp(p|_{\partial c_k})\longrightarrow Q_k:=\Supp(q|_{\partial c_k})
\]
be the functor induced by $f$, and for $k<n$ and $\epsilon\in\{-,+\}$ let $f_k^\epsilon\colon P_k^\epsilon\to Q_k^\epsilon$ be the functor induced by $f$ between the supports of $p\sigma_k^\epsilon$ and $q\sigma_k^\epsilon$ (\lk{lemma.1.3.3}{Lemma\nobreakspace 1.3.3\null }).
By \lk{section*.263}{Lemma\nobreakspace 3.1.12\null \nobreakspace\textup{{\textup  {(iii)}}\null }},
\begin{equation}\label{eq:unival-coarsening-boundary-pushout}
  f_{k+1}\simeq f_k^-\mathop{\amalg}_{f_k}f_k^+
  \qquad\text{in }\Fun([1],\Catn{n}),\quad 0\leq k<n.
\end{equation}

We show by induction on $k$ that $f_k$ exhibits the localization at the preimage of $\pi_0S(A,X)$ in $\pi_0\Gen_{>0}(P_k)$.
For $k=0$, $P_0=Q_0=\varnothing$.
For the step from $k$ to $k+1$, \lk{lemma.22.1.6}{Lemma\nobreakspace 22.1.6\null } and Step~1 show that $f_k^-$ and $f_k^+$ exhibit the localizations at the preimages of $\pi_0S(A,X)$ in $\pi_0\Gen_{>0}(P_k^\pm)$.
The pushout $P_{k+1}=P_k^-\amalg_{P_k}P_k^+$ is the image of a pushout of computads (\lk{lemma.3.1.12}{Lemma\nobreakspace 3.1.12\null }), so every element of $\pi_0\Gen_{>0}(P_{k+1})$ comes from $P_k^-$ or $P_k^+$ (\lk{lemma.2.1.7}{Lemma\nobreakspace 2.1.7\null }).
Hence \lk{equation.22.2}{Equation\nobreakspace 22.2\null } and \lk{lemma.10.2.4}{Lemma\nobreakspace 10.2.4\null } give the claim for $f_{k+1}$.

\emph{Step~4: inverting the erased strata of codimension less than $n$ turns $\rho_n(A)$ into $\rho_n(\At(\partial\mol X))$.}
Put $S_{<n}:=\coprod_{k=1}^{n-1}S_k(A,X)$.
Since $\mol A$ is an atom, $\rho_n(A)\simeq P_n\amalg_{\partial c_n}c_n$ (\lk{theorem.3.3.3}{Theorem\nobreakspace 3.3.3\null }).
The category $P_n$ is glued from faces of dimension less than $n$, so it has no generators of degree $n$, and for every $0\leq k<n$ the map $\Gen_k(P_n)\to\Gen_k(A)$ is an equivalence (\lk{definition.3.3.1}{Definition\nobreakspace 3.3.1\null }).
Hence the preimage of $\pi_0S(A,X)$ in $\pi_0\Gen_{>0}(P_n)$ is $\pi_0S_{<n}$.
By Step~3 and \lk{lemma.10.2.4}{Lemma\nobreakspace 10.2.4\null } with empty families on $\partial c_n$ and $c_n$, the functor
\[
  g:=f_n\amalg\id_{c_n}\colon
  \rho_n(A)\longrightarrow
  Q_n\mathop{\amalg}_{\partial c_n}c_n=\rho_n\bigl(\At(\partial\mol X)\bigr)
\]
exhibits the localization at $S_{<n}$.
It is the realization of $\At(\partial\mol H)$, so naturality of the counit gives $f\simeq\rho_n(\varepsilon_{\mol X})\circ g$ (\lk{theorem.3.3.3}{Theorem\nobreakspace 3.3.3\null }).

\emph{Step~5: $f$ exhibits the localization at $S(A,X)$.}
Let $\{o\}$ be the unique $0$-dimensional stratum of $A$, let $c$ be the codimension of the stratum of $X$ containing $o$, and put $r:=n-c$.
By \lk{lemma.22.1.8}{Lemma\nobreakspace 22.1.8\null }, $\mol X\simeq(\walkingid^r)^*U$ for a $c$-atom $U$.
The stratum $\{o\}$ is the unique generator of $\rho_n(A)$ of degree $n$ (\lk{corollary.20.6.13}{Corollary\nobreakspace 20.6.13\null }), and $g$ sends it to the unique generator $o'$ of $\rho_n(\At(\partial\mol X))$ of degree $n$.
\begin{enumerate}[label=\textup{(\alph*)}]
  \item \emph{Case $r=0$.}
  The stratum $\{o\}$ is not erased, so $S(A,X)=S_{<n}$.
  Since $\mol X$ is an $n$-atom, $\varepsilon_{\mol X}$ is an equivalence (\lk{theorem.3.3.3}{Theorem\nobreakspace 3.3.3\null }), and Step~4 proves the theorem.
  \item \emph{Case $r\geq1$.}
  The stratum $\{o\}$ is erased, so $S(A,X)=S_{<n}\amalg\{o\}$.
  By \lk{lemma.22.1.9}{Lemma\nobreakspace 22.1.9\null }, $\rho_n(\varepsilon_{\mol X})$ exhibits the localization at $o'$.
  By Step~4, the functor $g$ sends the generators in $S_{<n}$ to invertible cells.
  Hence $f\simeq\rho_n(\varepsilon_{\mol X})\circ g$ exhibits the localization at $S(A,X)$ (\lk{section*.1174}{Lemma\nobreakspace 10.2.3\null \nobreakspace\textup{{\textup  {(ii)}}\null }}). \qedhere
\end{enumerate}
\end{proof}

\section{Convex polyhedral partitions}\label{sec:unival-convex}

This section proves that every flag-transverse partition of $\R^n$ into convex polyhedra is flagged-stratified (\lk{theorem.22.2.2}{Theorem\nobreakspace 22.2.2\null }), and that a finite one with translation-invariant ends is a compact pasting diagram (\lk{corollary.22.2.3}{Corollary\nobreakspace 22.2.3\null }).

\begin{definition}[Convex polyhedral partitions]
\label{def:unival-convex-partition}
Let $n\geq1$.
A \emph{convex polyhedral partition} of $\R^n$ is a locally finite collection $\mathcal K$ of nonempty closed convex polyhedra in $\R^n$ satisfying:
\begin{enumerate}[label=\textup{(\roman*)}]
  \item\ilb{item:unival-convex-partition-partition} \emph{Partition:} $\R^n=\bigsqcup_{\tau\in\mathcal K}\relint(\tau)$;
  \item\ilb{item:unival-convex-partition-frontier} \emph{Frontier:} for all $\tau,\sigma\in\mathcal K$, $\relint(\tau)\cap\sigma\neq\varnothing\implies\tau\subseteq\sigma$.
\end{enumerate}
Its \emph{associated partition} of $\R^n$ is $E(\mathcal K):=\{\relint(\tau):\tau\in\mathcal K\}$.
We say that $\mathcal K$ is \emph{flag-transverse} if for every $\tau\in\mathcal K$ of dimension $d$, the restriction $\last_d|_{\operatorname{aff}(\tau)}\colon\operatorname{aff}(\tau)\to\R^d$ is an affine isomorphism.
For a partition $Y$ of $\R^n$, we say that $\mathcal K$ \emph{refines} $Y$ if for every $\tau\in\mathcal K$, $\relint(\tau)$ is contained in a single stratum of $Y$.
\end{definition}

\needspace{6\baselineskip}
\begin{theorem}[Convex-polyhedral recognition]
\label{thm:unival-convex-recognition}
Let $n\geq1$, and let $\mathcal K$ be a flag-transverse convex polyhedral partition of $\R^n$ (\lk{definition.22.2.1}{Definition\nobreakspace 22.2.1\null }).
Then $E(\mathcal K)$ is a flagged-stratified partition of $\FlagR{n}$ (\lk{definition.13.2.25}{Definition\nobreakspace 13.2.25\null }).
\end{theorem}
\begin{proof}[prf:unival-convex-recognition]
Triangulating the skeleta of the integer cubical grid $\Z^n$ so that each unit cube $C=z+[0,1]^n$ ($z\in\Z^n$) is subdivided compatibly with $\{\tau\cap C:\tau\in\mathcal K\}$ by relative subdivision (\lk{proposition.A.11.8}{Proposition\nobreakspace A.11.8\null }, \lk{proposition.A.11.13}{Proposition\nobreakspace A.11.13\null }) gives a locally finite triangulation compatible with $E(\mathcal K)$, whose label loci $\relint(\tau)$ are convex, hence connected.

We construct a row chart of spatial dimension $d=\dim\tau$ (\lk{definition.13.2.16}{Definition\nobreakspace 13.2.16\null }) at every $x\in\relint(\tau)$ by descending induction on $d\in\{n,\dots,0\}$.
If $d=n$, then $\relint(\tau)$ is open in $\R^n$ and $\id\colon\relint(\tau)\times\Cone(\varnothing)\to E(\mathcal K)|_{\relint(\tau)}$ is a row chart.
For $d<n$, put $V_\tau:=\operatorname{dir}(\tau)$ and $N:=\ker(\last_d)=\R^{n-d}\times\{0\}^d$.
By flag-transversality (\lk{definition.22.2.1}{Definition\nobreakspace 22.2.1\null }), $\R^n=V_\tau\oplus N$, and $\Phi_0(z,w):=(\last_d|_{\operatorname{aff}(\tau)})^{-1}(z)+w$ satisfies $\last_d\circ\Phi_0=\pr_{\R^d}$ and $\Phi_0(\last_d x,0)=x$.
By local finiteness and \lk{section*.2577}{Definition\nobreakspace 22.2.1\null \nobreakspace\textup{{\textup  {(ii)}}\null }}, a small ball $B_\varepsilon(x)$ meets only finitely many $\sigma\in\mathcal K$, all containing $\tau$.
For each $\sigma\supseteq\tau$, $V_\tau$ lies in the lineality space of the tangent cone $C_\sigma:=\R_{\geq0}(\sigma-x)$, so $C_\sigma=V_\tau\oplus K_\sigma$ with $K_\sigma:=C_\sigma\cap N$ and $(\relint(\sigma)-x)\cap B_\varepsilon(0)=(V_\tau\oplus\relint(K_\sigma))\cap B_\varepsilon(0)$ after shrinking $\varepsilon$.
Thus $N=\bigsqcup_{\sigma\supseteq\tau}\relint(K_\sigma)$ with $K_\tau=\{0\}$ and $\dim\sigma>d$ for all $\sigma\supsetneq\tau$.

Describe every $K_\sigma$ by finitely many homogeneous linear equations and weak inequalities on $N$.
The kernels of the nonzero linear forms that occur are a finite central arrangement of hyperplanes, whose closed cones form a finite fan in $N$ (\lk{definition.11.3.1}{Definition\nobreakspace 11.3.1\null }).
Each $\relint(K_\sigma)$ is a union of relative interiors of cones of this fan.
Let $w\in N\setminus\{0\}$, and let $t>0$ be small.
The affine isomorphism $(z,u)\mapsto\Phi_0(\last_d x+z,tu)$ identifies the partition of $\R^d\times N$ into the sets $\R^d\times\relint(K_\sigma)$ near $(0,w)$ with $E(\mathcal K)$ near $\Phi_0(\last_d x,tw)$.
This point lies in $\relint(\sigma)$ for some $\sigma\supsetneq\tau$, so the induction hypothesis gives a labelled basic chart of $\R^d\times N$ at $(0,w)$ (\lk{definition.11.3.7}{Definition\nobreakspace 11.3.7\null }).
Applying \lk{lemma.11.3.13}{Lemma\nobreakspace 11.3.13\null } with the radial function $w\mapsto\norm{w}_1$ produces a compact $L\in\PLStrat$ and a PL isomorphism $h\colon\Cone(L)\xrightarrow{\cong}N$.
Let $V\subseteq\R^d$ be a small open box around $\last_d x$, let $\eta>0$ be small, and let $O\subseteq\R^n$ be the image of the map
\[
  \varphi:=\Phi_0\circ\bigl(\id_V\times(h\circ\operatorname{sh}_\eta)\bigr)\colon V\times\Cone(L)\xrightarrow{\;\cong\;}E(\mathcal K)|_O.
\]
By \lk{lemma.11.2.24}{Lemma\nobreakspace 11.2.24\null }\lk{section*.1283}{\textup{{\textup  {(i)}}\null }}--\lk{section*.1284}{\textup{{\textup  {(ii)}}\null }}, $\varphi$ is a row chart satisfying $\last_d\circ\varphi=\pr_V$ and $\varphi(V\times\{0\})=\relint(\tau)\cap O$.

By \lk{lemma.11.3.11}{Lemma\nobreakspace 11.3.11\null }, \lk{proposition.13.4.48}{Proposition\nobreakspace 13.4.48\null }, and \lk{corollary.13.4.44}{Corollary\nobreakspace 13.4.44\null }, $E(\mathcal K)$ is flagged-stratified.
\end{proof}

\begin{corollary}[Finite convex partitions are compact pasting diagrams]
\label{cor:unival-convex-recognition-finite}
Let $n\geq1$, and let $\mathcal K$ be a finite flag-transverse convex polyhedral partition of $\R^n$ (\lk{definition.22.2.1}{Definition\nobreakspace 22.2.1\null }).
Suppose there exists $R>0$ such that, for every $1\leq i\leq n$ and every $\epsilon\in\{-,+\}$, $E(\mathcal K)$ is translation-invariant in $x_i$ on $\{\epsilon x_i>R\}$.
Then $E(\mathcal K)\in\Past(\FlagR{n})$, every stratum of $E(\mathcal K)$ is contractible, and for every $0\leq k\leq n$, $\Gen_k(\mol E(\mathcal K))$ is finite discrete.
\end{corollary}
\begin{proof}[prf:unival-convex-recognition-finite]
By \lk{theorem.22.2.2}{Theorem\nobreakspace 22.2.2\null } and the end-invariance hypothesis, $E(\mathcal K)\in\Past(\FlagR{n})$ (\lk{definition.13.6.2}{Definition\nobreakspace 13.6.2\null }).
Because $\mathcal K$ is finite and every stratum $\relint(\tau)$ is convex, hence contractible, \lk{corollary.20.6.13}{Corollary\nobreakspace 20.6.13\null } implies that $\Gen_k(\mol E(\mathcal K))$ is finite discrete for every $0\leq k\leq n$.
\end{proof}

\section{Convex refinement}\label{sec:unival-convex-refinement}

This section proves that every compact pasting diagram is connected by a path to a spatial coarsening of a finite flag-transverse convex polyhedral partition (\lk{theorem.22.3.10}{Theorem\nobreakspace 22.3.10\null }).
We first straighten the ends of the diagram (\lk{proposition.22.3.3}{Proposition\nobreakspace 22.3.3\null }) and subdivide it into convex polyhedra (\lk{lemma.22.3.5}{Lemma\nobreakspace 22.3.5\null }).
A small generic shear makes these polyhedra flag-transverse (\lk{lemma.22.3.9}{Lemma\nobreakspace 22.3.9\null }) and moves the diagram along a compact pasting family (\lk{lemma.22.3.8}{Lemma\nobreakspace 22.3.8\null }).
Convex recognition then shows that the sheared subdivision is a compact pasting diagram (\lk{corollary.22.2.3}{Corollary\nobreakspace 22.2.3\null }).
Since spatial coarsenings are localizations, the Localization Formula holds for all molecules (\lk{corollary.22.3.11}{Corollary\nobreakspace 22.3.11\null }).

\begin{definition}[Globularly collared partitions]
\label{def:unival-globularly-collared}
Let $n\geq1$ and $R>0$.
A partition $Y$ of $\R^n$ into connected sets is \emph{globularly collared} beyond $R$ if, for all $1\leq j\leq n$ and $\epsilon\in\{-,+\}$, every two points $x,x'\in\{\epsilon x_j>R\}$ with $x'-x\in\operatorname{span}(e_j,\ldots,e_n)$ lie in the same member of $Y$.
\end{definition}

In the end $\{\epsilon x_j>R\}$, such a partition depends only on the coordinates $x_1,\ldots,x_{j-1}$.
In particular, if a compact pasting diagram is globularly collared beyond $R$, then $R$ is an end radius of it.

\begin{definition}[Globular normal families]
\label{def:unival-globular-normal-families}
Let $m\geq0$, and let $P$ be a parameter polytope.
A boundary profile $B\in\ProfOp_{m,0}(P)$ (\lk{definition.13.8.14}{Definition\nobreakspace 13.8.14\null }) is \emph{globular} if, for all $1\leq j\leq m$ and $\epsilon\in\{-,+\}$, there exists $Z_j^\epsilon\in\Norm_{j-1,0}(P)$ (\lk{definition.13.8.7}{Definition\nobreakspace 13.8.7\null }) with
\[
  B_{\{j\}}^\epsilon=Z_j^\epsilon\times[-1,1]_{\mathrm{st}}^{m-j}.
\]
A normal family $F\in\Norm_{m,0}(P)$ is \emph{globular} if $\partial F$ is globular.
For $P=\Delta^p$ with $p\geq0$, the globular boundary profiles and the globular normal families are the $p$-simplices of
\[
  \ProfOp_{m,0}^{\mathrm{glob}}\subseteq\ProfOp_{m,0},
  \qquad
  \Norm_{m,0}^{\mathrm{glob}}\subseteq\Norm_{m,0}.
\]
\end{definition}

These are simplicial subsets, because base change commutes with collar profiles and with products (\lk{section*.1553}{Theorem\nobreakspace 13.9.1\null \nobreakspace\textup{{\textup  {(iv)}}\null }}, \lk{section*.1382}{Lemma\nobreakspace 13.3.3\null \nobreakspace\textup{{\textup  {(ii)}}\null }}).

\needspace{7\baselineskip}
\begin{proposition}[Globular collars are homotopically free]
\label{prop:unival-globular-normal-equivalence}
For every $m\geq0$, the inclusions (\lk{definition.22.3.2}{Definition\nobreakspace 22.3.2\null })
\[
  \ProfOp_{m,0}^{\mathrm{glob}}\hookrightarrow\ProfOp_{m,0},
  \qquad
  \Norm_{m,0}^{\mathrm{glob}}\hookrightarrow\Norm_{m,0}
\]
are weak equivalences of Kan complexes.
\end{proposition}
\begin{proof}[prf:unival-globular-normal-equivalence]
The simplicial sets $\ProfOp_{m,0}$ and $\Norm_{m,0}$ are Kan complexes, and $\partial\colon\Norm_{m,0}\to\ProfOp_{m,0}$ is a Kan fibration (\lk{section*.1613}{Theorem\nobreakspace 13.11.21\null \nobreakspace\textup{{\textup  {(i)}}\null }}).
We induct on $m$.
For $m=0$, both inclusions are the identity of a point.
Let $m\geq1$, and assume the claim for $m-1$.

\emph{Step~1: slab insertion $i\colon\ProfOp_{m-1,0}\to\operatorname{Rem}_m$ is a weak equivalence.}
Let $(K,\eta)\in\mathcal F_{m-1}$ (\lk{notation.13.6.1}{Notation\nobreakspace 13.6.1\null }).
Its face threshold $r_K=m-\min K+1-\abs{K}$ in ambient dimension $m$ is at least $1$, and its face threshold in ambient dimension $m-1$ is $r_K-1$ (\lk{notation.13.6.5}{Notation\nobreakspace 13.6.5\null }).
Put
\[
  \operatorname{Rem}_m:=\lim_{(K,\eta)\in\mathcal F_{m-1}}\Norm_{m-\abs{K},0}^{\geq r_K},
  \qquad
  \ProfOp_{m-1,0}=\lim_{(K,\eta)\in\mathcal F_{m-1}}\Norm_{m-1-\abs{K},0}^{\geq r_K-1}.
\]
Restriction to the negative and positive facets in the last coordinate defines maps $\ev_-,\ev_+\colon\operatorname{Rem}_m\to\ProfOp_{m-1,0}$.
Slab insertion $E\mapsto E\times[-1,1]_{\mathrm{st}}$ defines a map $i\colon\ProfOp_{m-1,0}\to\operatorname{Rem}_m$ such that $(\ev_-,\ev_+)\circ i$ is the diagonal $\Delta$ (\lk{section*.1652}{Lemma\nobreakspace 14.3.6\null \nobreakspace\textup{{\textup  {(ii)}}\null }}).

On every object of $\mathcal F_{m-1}$, slab insertion is a homotopy equivalence (\lk{theorem.14.3.10}{Theorem\nobreakspace 14.3.10\null }).
By \lk{section*.1362}{Theorem\nobreakspace 13.1.3\null \nobreakspace\textup{{\textup  {(iii)}}\null }}, it remains to check that both diagrams satisfy the matching-fibration hypothesis of \lk{theorem.13.1.3}{Theorem\nobreakspace 13.1.3\null }.
For the second diagram, this is \lk{section*.1614}{Theorem\nobreakspace 13.11.21\null \nobreakspace\textup{{\textup  {(ii)}}\null }}.
For the first diagram, let $(K,\eta)\in\mathcal F_{m-1}$, put $a:=m-\abs{K}$, and let $\mathcal F_a'\subseteq\mathcal F_a$ be the set of all $(J,\epsilon)$ with $J\neq\{a\}$.
A compatible family over $\mathcal F_a'$ is determined by its components with $a\notin J$, because the component at $J\cup\{a\}$ is a facet of the component at $J$.
Hence the matching map at $(K,\eta)$ is the composite
\[
  \Norm_{a,0}^{\geq r_K}
  \xrightarrow{\;\partial\;}
  \ProfOp_{a,0}^{\geq r_K}
  \longrightarrow
  \lim_{(J,\epsilon)\in\mathcal F_a'}\Norm_{a-\abs{J},0}^{\geq(r_K)_J}.
\]
The first map is a Kan fibration (\lk{section*.1613}{Theorem\nobreakspace 13.11.21\null \nobreakspace\textup{{\textup  {(i)}}\null }}).
The second is a Kan fibration because $\mathcal F_a'$ is upward closed (\lk{section*.1361}{Theorem\nobreakspace 13.1.3\null \nobreakspace\textup{{\textup  {(ii)}}\null }}).

\emph{Step~2: boundary profiles and globular boundary profiles are pullbacks.}
A boundary profile $B\in\ProfOp_{m,0}$ consists of its last facets $B_{\{m\}}^\pm\in\Norm_{m-1,0}$ and of the family $B':=(B_K^\eta)_{(K,\eta)\in\mathcal F_{m-1}}\in\operatorname{Rem}_m$, subject to $\partial B_{\{m\}}^\pm=\ev_\pm(B')$.
Its remaining components, at $(K\cup\{m\},\eta\sqcup\pm)$, are faces of both.
This gives the first of the pullbacks
\begin{equation}\label{eq:unival-globular-profile-pullbacks}
  \begin{aligned}
    \ProfOp_{m,0}
    &\cong(\Norm_{m-1,0})^2\mathop{\times}_{(\ProfOp_{m-1,0})^2}\operatorname{Rem}_m,\\
    \ProfOp_{m,0}^{\mathrm{glob}}
    &\cong(\Norm_{m-1,0}^{\mathrm{glob}})^2\mathop{\times}_{(\ProfOp_{m-1,0}^{\mathrm{glob}})^2}\ProfOp_{m-1,0}^{\mathrm{glob}},
  \end{aligned}
\end{equation}
formed along $\partial\times\partial$ and along $(\ev_-,\ev_+)$ and $\Delta$, respectively.
For the second, we show that $B$ is globular if and only if $B_{\{m\}}^-$ and $B_{\{m\}}^+$ are globular and $B'$ lies in the image of~$i$.

Let $B$ be globular with factors $Z_j^\epsilon$.
Let $(K,\eta)\in\mathcal F_{m-1}$, put $j:=\min K$, and let $\epsilon$ be the value of $\eta$ at $j$.
Since $B_K^\eta$ is a face of $B_{\{j\}}^\epsilon$, we have $B_K^\eta=Z_j^\epsilon\times[-1,1]_{\mathrm{st}}^{r_K}$ with $r_K\geq1$ (\lk{section*.1652}{Lemma\nobreakspace 14.3.6\null \nobreakspace\textup{{\textup  {(ii)}}\null }}).
Hence $B'=i(\ev_-(B'))$.
For $j<m$, the facet of $B_{\{m\}}^\pm$ at $(\{j\},\epsilon)$ is the last facet $Z_j^\epsilon\times[-1,1]_{\mathrm{st}}^{m-1-j}$ of $B_{\{j\}}^\epsilon$, so $B_{\{m\}}^\pm$ is globular.
Conversely, if $B'=i(C)$ and $B_{\{m\}}^\pm$ are globular, then $C=\partial B_{\{m\}}^-$ is globular and $B_{\{j\}}^\epsilon=C_{\{j\}}^\epsilon\times[-1,1]_{\mathrm{st}}$ for $j<m$, so $B$ is globular.

\emph{Step~3: the inclusions in dimension $m$ are weak equivalences of Kan complexes.}
By definition, $\Norm_{m,0}^{\mathrm{glob}}$ is the preimage of $\ProfOp_{m,0}^{\mathrm{glob}}$ under $\partial$, and likewise in dimension $m-1$.
Pullbacks of Kan fibrations are Kan fibrations, and their pullback squares are homotopy cartesian (\lk{proposition.13.1.1}{Proposition\nobreakspace 13.1.1\null }).
Hence both pullbacks in \lk{equation.22.3}{Equation\nobreakspace 22.3\null } are homotopy pullbacks.
The inclusions in dimension $m-1$ and the composite $\ProfOp_{m-1,0}^{\mathrm{glob}}\hookrightarrow\ProfOp_{m-1,0}\xrightarrow{i}\operatorname{Rem}_m$ map the second pullback to the first.
They are weak equivalences by the induction hypothesis and Step~1, so $\ProfOp_{m,0}^{\mathrm{glob}}\hookrightarrow\ProfOp_{m,0}$ is a weak equivalence.
Pulling back along the Kan fibration $\partial$ shows that $\Norm_{m,0}^{\mathrm{glob}}\hookrightarrow\Norm_{m,0}$ is a weak equivalence.
The projections $\ProfOp_{m,0}^{\mathrm{glob}}\to\ProfOp_{m-1,0}^{\mathrm{glob}}$ and $\partial\colon\Norm_{m,0}^{\mathrm{glob}}\to\ProfOp_{m,0}^{\mathrm{glob}}$ are Kan fibrations, so both sources are Kan complexes.
\end{proof}

\begin{lemma}[Globular normal families give globularly collared diagrams]
\label{lem:unival-globular-normal-collars}
Let $n\geq1$, let $F\in\Norm_{n,0,0}^{\mathrm{glob}}$ (\lk{definition.22.3.2}{Definition\nobreakspace 22.3.2\null }), and let $R$ be an end radius of $Y:=\operatorname{int}F\in\Past(\FlagR{n})$ (\lk{theorem.13.8.11}{Theorem\nobreakspace 13.8.11\null }).
Then $Y$ is globularly collared beyond $R$ (\lk{definition.22.3.1}{Definition\nobreakspace 22.3.1\null }).
\end{lemma}
\begin{proof}[prf:unival-globular-normal-collars]
Let $1\leq j\leq n$ and $\epsilon\in\{-,+\}$, and let $x,x'\in\{\epsilon x_j>R\}$ satisfy $x'-x\in\operatorname{span}(e_j,\ldots,e_n)$.
By \lk{section*.1542}{Proposition\nobreakspace 13.8.13\null \nobreakspace\textup{{\textup  {(ii)}}\null }} and \lk{proposition.13.8.17}{Proposition\nobreakspace 13.8.17\null }, the end restriction of $Y$ is
\[
  Y_{\{j\}}^\epsilon
  =\operatorname{int}\bigl(F_{\{j\}}^\epsilon\bigr)
  =\operatorname{int}(Z_j^\epsilon)\times\R^{n-j}.
\]
The points $p_{\{j\}}(x)$ and $p_{\{j\}}(x')$ of $\R^{n-1}$ have the same first $j-1$ coordinates (\lk{section*.1503}{Notation\nobreakspace 13.6.1\null \nobreakspace\textup{{\textup  {(1)}}\null }}), so they lie in the same member of $Y_{\{j\}}^\epsilon$.
By \lk{definition.13.6.9}{Definition\nobreakspace 13.6.9\null } and \lk{lemma.13.6.8}{Lemma\nobreakspace 13.6.8\null }, $x$ and $x'$ lie in the same stratum of~$Y$.
\end{proof}

A globularly collared diagram has a convex subdivision that is again globularly collared.

\needspace{6\baselineskip}
\begin{lemma}[Convex subdivision]
\label{lem:unival-convex-subdivision}
Let $n\geq1$, and let $Y\in\Past(\FlagR{n})$ be globularly collared beyond $R$ (\lk{definition.22.3.1}{Definition\nobreakspace 22.3.1\null }).
Then there exists a finite convex polyhedral partition $\mathcal C$ of $\R^n$ that refines $Y$ (\lk{definition.22.2.1}{Definition\nobreakspace 22.2.1\null }) such that $E(\mathcal C)$ is globularly collared beyond $R+1$.
\end{lemma}
\begin{proof}[prf:unival-convex-subdivision]
Put $R_0:=R+1$ and $Q_m:=[-R_0,R_0]^m$, and write $x_{<j}:=(x_1,\ldots,x_{j-1})$ for $x\in\R^n$.

\emph{Step~1: compatible triangulations of cubes.}
The partition $Y$ admits a compatible triangulation (\lk{definition.13.2.25}{Definition\nobreakspace 13.2.25\null }).
By \lk{proposition.A.11.8}{Proposition\nobreakspace A.11.8\null }, we may choose, recursively for $m=0,\ldots,n$, finite linear triangulations $\mathcal T_m$ of $Q_m$ such that:
\begin{enumerate}[label=\textup{(\arabic*)}]
  \item\ilb{item:unival-convex-subdivision-cubes} for all $1\leq j\leq m$, $\epsilon\in\{-,+\}$, and $\sigma\in\mathcal T_{j-1}$, the polytope $\sigma\times\{\epsilon R_0\}\times Q_{m-j}$ is a union of simplices of $\mathcal T_m$;
  \item\ilb{item:unival-convex-subdivision-diagram} if $m<n$, then for all $\sigma\in\mathcal T_m$ and $\epsilon\in\{-,+\}$, the set $\relint(\sigma)\times\{\epsilon R_0\}\times\{0\}^{n-m-1}$ lies in a single stratum of $Y$, and if $m=n$, then for every $\sigma\in\mathcal T_n$, $\relint(\sigma)$ lies in a single stratum of $Y$.
\end{enumerate}

\emph{Step~2: the collection $\mathcal C$ is a finite convex polyhedral partition.}
For $1\leq j\leq n$, $\epsilon\in\{-,+\}$, and $\sigma\in\mathcal T_{j-1}$, let
\[
  C_j^\epsilon(\sigma):=\{x\in\R^n:x_{<j}\in\sigma,\ \epsilon x_j\geq R_0\},
\]
and let $\mathcal C$ consist of the simplices of $\mathcal T_n$ and of all polyhedra $C_j^\epsilon(\sigma)$.
The relative interior of $C_j^\epsilon(\sigma)$ is given by $x_{<j}\in\relint(\sigma)$ and $\epsilon x_j>R_0$.
Hence a point $x\in\R^n\setminus Q_n$ lies in $\relint(C_j^\epsilon(\sigma))$ exactly when $j$ is the least index with $\abs{x_j}>R_0$, $\epsilon$ is the sign of $x_j$, and $x_{<j}\in\relint(\sigma)$.
Every point of $Q_n$ lies in the relative interior of exactly one simplex of $\mathcal T_n$ and of no $C_j^\epsilon(\sigma)$.
This proves \lk{section*.2576}{Definition\nobreakspace 22.2.1\null \nobreakspace\textup{{\textup  {(i)}}\null }}.

For \lk{section*.2577}{Definition\nobreakspace 22.2.1\null \nobreakspace\textup{{\textup  {(ii)}}\null }}, let $\tau,\tau'\in\mathcal C$ and $x\in\relint(\tau)\cap\tau'$.
We show that $\tau\subseteq\tau'$.
\begin{enumerate}[label=\textup{(\alph*)}]
  \item If $\tau,\tau'\in\mathcal T_n$, this holds because $\mathcal T_n$ is a triangulation.
  \item If $\tau\in\mathcal T_n$ and $\tau'=C_j^\epsilon(\sigma)$, then $\tau'\cap Q_n=\sigma\times\{\epsilon R_0\}\times Q_{n-j}$ is a union of simplices of $\mathcal T_n$ by~\lk{section*.2583}{\textup{{\textup  {(1)}}\null }}, and therefore contains $\tau$.
  \item If $\tau=C_i^\eta(\rho)$, then $x\notin Q_n$, so $\tau'=C_j^\epsilon(\sigma)$.
  Since $x_{<j}\in Q_{j-1}$, we have $j\leq i$.
  If $j=i$, then $\epsilon=\eta$ and $\relint(\rho)$ meets $\sigma$, so $\rho\subseteq\sigma$ and $\tau\subseteq\tau'$.
  If $j<i$, then $\abs{x_j}\leq R_0$, so $x_{<i}$ lies in $\sigma\times\{\epsilon R_0\}\times Q_{i-1-j}$.
  By~\lk{section*.2583}{\textup{{\textup  {(1)}}\null }}, this polytope is a union of simplices of $\mathcal T_{i-1}$ and contains $\rho$, so $\tau\subseteq\tau'$.
\end{enumerate}

\emph{Step~3: $\mathcal C$ refines $Y$, and $E(\mathcal C)$ is globularly collared beyond $R_0$.}
For a simplex of $\mathcal T_n$, the first claim is \lk{section*.2584}{\textup{{\textup  {(2)}}\null }}.
Every $x\in\relint(C_j^\epsilon(\sigma))$ lies in the same stratum of $Y$ as $(x_{<j},\epsilon R_0,0,\ldots,0)$, because $Y$ is globularly collared beyond $R<R_0$.
By \lk{section*.2584}{\textup{{\textup  {(2)}}\null }}, this stratum does not depend on~$x$.

Let $x,x'\in\{\epsilon x_j>R_0\}$ with $x'-x\in\operatorname{span}(e_j,\ldots,e_n)$, and let $i$ be the least index with $\abs{x_i}>R_0$.
Then $i\leq j$ and $x_{<j}=x'_{<j}$.
Hence $i$ is also the least index with $\abs{x'_i}>R_0$, the signs of $x_i$ and $x'_i$ agree, and $x_{<i}=x'_{<i}$.
By Step~2, $x$ and $x'$ lie in the same member of $E(\mathcal C)$.
\end{proof}

The polyhedra of this subdivision need not be flag-transverse.
We tilt them by a unit lower-triangular matrix close to the identity.
To stay among compact pasting families, we clamp the linear path from the identity to this matrix.
The proof bounds the slopes of row charts as in \lk{chapter.24}{Chapter\nobreakspace 24\null }, and the results that we use from there do not depend on the present chapter.

\begin{notation}[Clamped shears]
\label{not:unival-clamped-shears}
Let $n\geq1$, let $U_n^-\subseteq\mathrm{GL}_n(\R)$ be the group of unit lower-triangular matrices, and let $G\in U_n^-$.
Write $\nu(G):=\max_{1\leq p\leq n}\sum_{q<p}\abs{G_{p,q}}$ for the operator norm of $G-\id$ with respect to the sup norm.
For $s\geq0$, let $\clamp_s\colon\R^n\to\R^n$ be the map with coordinates $\clamp_s(x)_i=\max\{-s,\min\{s,x_i\}\}$.
For $R>0$, the \emph{clamped shear} of $G$ with radius $R$ is the map
\[
  H\colon\R^n\times[0,1]\longrightarrow\R^n\times[0,1],
  \qquad
  H(x,t)=\bigl(x+(G-\id)\clamp_{tR}(x),\,t\bigr).
\]
Write $H_t\colon\R^n\to\R^n$ for its restriction to $\R^n\times\{t\}$.
\end{notation}

\begin{lemma}[Clamped shears preserve globular collars]
\label{lem:unival-lower-shear-collars}
Let $n\geq1$, let $Y$ be a partition of $\R^n$ that is globularly collared beyond $R$ (\lk{definition.22.3.1}{Definition\nobreakspace 22.3.1\null }), and let $H$ be the clamped shear of $G\in U_n^-$ with radius $R$ (\lk{notation.22.3.6}{Notation\nobreakspace 22.3.6\null }).
\begin{enumerate}[label=\textup{(\roman*)}]
  \item\ilb{item:unival-lower-shear-collars-homeomorphism} $H$ is a PL homeomorphism over $[0,1]$, and $H_0=\id_{\R^n}$.
  \item\ilb{item:unival-lower-shear-collars-endpoint} $(H_1)_*Y=G_*Y$.
  \item\ilb{item:unival-lower-shear-collars-radius} For every $t\in[0,1]$, $(H_t)_*Y$ is globularly collared beyond $(1+\nu(G))R$.
\end{enumerate}
\end{lemma}
\begin{proof}[prf:unival-lower-shear-collars]
The map $H_t$ is given by the triangular system
\begin{equation}\label{eq:unival-clamped-shear-system}
  H_t(x)_i=x_i+\sum_{q<i}G_{i,q}\clamp_{tR}(x)_q
  \qquad(1\leq i\leq n).
\end{equation}

\emph{Assertion~\lk{section*.2585}{\textup{{\textup  {(i)}}\null }}.}
The map $(x,t)\mapsto\clamp_{tR}(x)$ is PL (\lk{proposition.A.11.2}{Proposition\nobreakspace A.11.2\null }).
Solving \lk{equation.22.4}{Equation\nobreakspace 22.4\null } successively for $x_1,\ldots,x_n$ expresses $x$ as a PL function of $(H_t(x),t)$.
Hence $H$ is a PL homeomorphism over $[0,1]$.
Since $\clamp_0=0$, $H_0=\id_{\R^n}$.

\emph{Assertion~\lk{section*.2586}{\textup{{\textup  {(ii)}}\null }}.}
Let $y\in\R^n$, $x:=H_1^{-1}(y)$, and $x':=G^{-1}y$.
We show that $x$ and $x'$ lie in the same member of $Y$.
If $\abs{x_i}\leq R$ for all $i$, then $Gx=H_1(x)=y$ and $x=x'$.
Otherwise let $j$ be the least index with $\abs{x_j}>R$.
By \lk{equation.22.4}{Equation\nobreakspace 22.4\null }, $x_1,\ldots,x_j$ solve the first $j$ equations of $Gx=y$, so $x_i=x'_i$ for all $i\leq j$.
Hence $x$ and $x'$ lie in the same member of $Y$ by its collar in direction $x_j$.

\emph{Assertion~\lk{section*.2587}{\textup{{\textup  {(iii)}}\null }}.}
Let $1\leq j\leq n$ and $\epsilon\in\{-,+\}$, and let $y,y'\in\{\epsilon y_j>(1+\nu(G))R\}$ satisfy $y'-y\in\operatorname{span}(e_j,\ldots,e_n)$.
Put $x:=H_t^{-1}(y)$ and $x':=H_t^{-1}(y')$.
By \lk{equation.22.4}{Equation\nobreakspace 22.4\null }, the first $j-1$ coordinates of $x$ and $x'$ agree, and
\[
  \abs{x_j-y_j}\leq\nu(G)R,
  \qquad
  \abs{x'_j-y'_j}\leq\nu(G)R.
\]
Hence $\epsilon x_j>R$ and $\epsilon x'_j>R$, so $x$ and $x'$ lie in the same member of $Y$.
\end{proof}

\needspace{6\baselineskip}
\begin{lemma}[Small shears move diagrams along compact pasting families]
\label{lem:unival-clamped-shear}
Let $n\geq1$, and let $Y\in\Past(\FlagR{n})$ be globularly collared beyond $R$ (\lk{definition.22.3.1}{Definition\nobreakspace 22.3.1\null }) and $\Lambda$-tame (\lk{definition.24.1.12}{Definition\nobreakspace 24.1.12\null }).
Let $G\in U_n^-$ satisfy $\nu(G)(1+\Lambda)<1$, and let $H$ be its clamped shear with radius $R$ (\lk{notation.22.3.6}{Notation\nobreakspace 22.3.6\null }).
Then $H_*(Y\times[0,1])$ is a compact pasting family over $[0,1]$ that restricts to $Y$ at $t=0$ and to $G_*Y$ at $t=1$.
\end{lemma}
\begin{proof}[prf:unival-clamped-shear]
Put $\mathcal E:=H_*(Y\times[0,1])=\{H(\sigma\times[0,1]):\sigma\in Y\}$.

\emph{Step~1: $\mathcal E$ is a substratification of $\R^n\times[0,1]$.}
Since $\sigma\times[0,1]$ is connected for every stratum $\sigma$ of $Y$, $Y\times[0,1]$ is the base change of $Y$ along $[0,1]\to\{\bullet\}$ (\lk{definition.13.3.2}{Definition\nobreakspace 13.3.2\null }).
It is a compact pasting family by \lk{section*.1551}{Theorem\nobreakspace 13.9.1\null \nobreakspace\textup{{\textup  {(ii)}}\null }}, and hence a substratification of $\R^n\times[0,1]$ by \lk{corollary.13.4.44}{Corollary\nobreakspace 13.4.44\null }.
The claim follows because $H$ is a PL homeomorphism (\lk{section*.2585}{Lemma\nobreakspace 22.3.7\null \nobreakspace\textup{{\textup  {(i)}}\null }}, \lk{section*.1383}{Lemma\nobreakspace 13.3.3\null \nobreakspace\textup{{\textup  {(iii)}}\null }}).

\emph{Step~2: $\mathcal E$ admits a row chart at every point.}
Let $(x_0,t_0)\in\R^n\times[0,1]$.
Choose a row chart $\varphi\colon V\times\Cone(L)\xrightarrow{\cong}Y|_W$ at $x_0$ with slopes at most $\Lambda$, and let $d$ be its spatial dimension.
Then $\varphi\times\id_{[0,1]}$ is a chart of $Y\times[0,1]$ at $(x_0,t_0)$, and its leaf over $(c,t)$ is the leaf $\ell_c$ of $\varphi$ over $c\in\Cone(L)$ (\lk{definition.24.1.11}{Definition\nobreakspace 24.1.11\null }).
By \lk{lemma.24.2.14}{Lemma\nobreakspace 24.2.14\null }, it suffices to show that $\last_d\circ H_t$ is injective on $\ell_c$ for all $c\in\Cone(L)$ and $t\in[0,1]$.

Let $x,x'\in\ell_c$ satisfy $\last_d(H_t(x))=\last_d(H_t(x'))$, and put $u:=x-x'$.
The slope bound gives $\norm{u}_\infty\leq(1+\Lambda)\norm{\last_d(u)}_\infty$.
Since $\clamp_{tR}$ is $1$-Lipschitz for the sup norm,
\[
  \begin{aligned}
    \norm{\last_d(u)}_\infty
    &=\norm[\big]{\last_d\bigl((G-\id)(\clamp_{tR}(x)-\clamp_{tR}(x'))\bigr)}_\infty\\
    &\leq\nu(G)\norm{u}_\infty
    \leq\nu(G)(1+\Lambda)\norm{\last_d(u)}_\infty.
  \end{aligned}
\]
Since $\nu(G)(1+\Lambda)<1$, we obtain $\last_d(u)=0$, and hence $u=0$.

\emph{Step~3: $\mathcal E$ is a compact pasting family with the stated endpoints.}
By Steps~1 and~2 and \lk{corollary.13.4.44}{Corollary\nobreakspace 13.4.44\null }, $\mathcal E$ is flagged-stratified.
By \lk{section*.2587}{Lemma\nobreakspace 22.3.7\null \nobreakspace\textup{{\textup  {(iii)}}\null }}, $(1+\nu(G))R$ is an end radius of $\mathcal E$, so $\mathcal E\in\Past(\FlagR{n}\times[0,1])$ (\lk{definition.13.6.2}{Definition\nobreakspace 13.6.2\null }).
The endpoints are $(H_0)_*Y=Y$ and $(H_1)_*Y=G_*Y$ by \lk{section*.2585}{Lemma\nobreakspace 22.3.7\null \nobreakspace\textup{{\textup  {(i)}}\null }} and \lk{section*.2586}{Lemma\nobreakspace 22.3.7\null \nobreakspace\textup{{\textup  {(ii)}}\null }}.
\end{proof}

\begin{lemma}[Generic shears are flag-transverse]
\label{lem:unival-generic-lower-shear}
Let $n\geq1$, and let $\mathcal V$ be a finite collection of affine subspaces of $\R^n$.
Then the set of all $G\in U_n^-$ (\lk{notation.22.3.6}{Notation\nobreakspace 22.3.6\null }) such that, for every $W\in\mathcal V$, the map
\[
  \last_{\dim W}|_{G(W)}\colon G(W)\longrightarrow\R^{\dim W}
\]
is an affine isomorphism, is open and dense in $U_n^-$.
\end{lemma}
\begin{proof}[prf:unival-generic-lower-shear]
A finite intersection of open dense subsets is open and dense, so we may assume that $\mathcal V=\{W\}$.
Put $d:=\dim W$.
If $d=0$, every $G\in U_n^-$ satisfies the condition.
Let $d\geq1$, and let $B$ be an $n\times d$ matrix whose columns form a basis of the linear subspace parallel to $W$.
The condition on $G$ is that the minor of $GB$ formed by the last $d$ rows does not vanish.
This minor is a polynomial in the entries of $G$, so its nonvanishing locus is open, and it is dense unless the polynomial is zero.

Choose rows $r_1<\cdots<r_d$ of $B$ whose minor $\beta$ is nonzero.
Then $r_k\leq n-d+k$ for $1\leq k\leq d$.
For $\lambda\in\R$, let $G_\lambda\in U_n^-$ have the entry $\lambda$ in position $(n-d+k,r_k)$ for every $k$ with $r_k<n-d+k$, and let all other off-diagonal entries of $G_\lambda$ be $0$.
If $r_k<n-d+k$, then row $n-d+k$ of $G_\lambda B$ is row $n-d+k$ of $B$ plus $\lambda$ times row $r_k$ of $B$.
If $r_k=n-d+k$, it is row $r_k$ of $B$.
Hence the minor of $G_\lambda B$ formed by the last $d$ rows is a polynomial in $\lambda$ with leading term $\beta\lambda^e$, where $e$ is the number of $k$ with $r_k<n-d+k$.
In particular, it is not zero.
\end{proof}

\needspace{6\baselineskip}
\begin{theorem}[Convex-polyhedral refinement]
\label{thm:unival-convex-refinement}
Let $n\geq1$ and $X\in\Past(\FlagR{n})$.
Then there exist a path in $\PastR{n}_0$ from $X$ to a globularly collared diagram $X'\in\Past(\FlagR{n})$ (\lk{definition.22.3.1}{Definition\nobreakspace 22.3.1\null }) and a finite flag-transverse convex polyhedral partition $\mathcal K$ of $\R^n$ (\lk{definition.22.2.1}{Definition\nobreakspace 22.2.1\null }) such that $E(\mathcal K)\in\Past(\FlagR{n})$ and $E(\mathcal K)\to X'$ is a spatial coarsening.
\end{theorem}
\begin{proof}[prf:unival-convex-refinement]
\emph{Step~1: a globularly collared diagram $Y$ in the path component of $X$.}
By \lk{proposition.22.3.3}{Proposition\nobreakspace 22.3.3\null } and \lk{corollary.13.9.4}{Corollary\nobreakspace 13.9.4\null }, there are a globular normal family $F\in\Norm_{n,0,0}^{\mathrm{glob}}$ and a path in $\PastR{n}_0$ from $X$ to $Y:=\operatorname{int}F$.
By \lk{lemma.22.3.4}{Lemma\nobreakspace 22.3.4\null }, $Y$ is globularly collared beyond some $R>0$.

\emph{Step~2: a convex subdivision $\mathcal C$ of $Y$.}
By \lk{lemma.22.3.5}{Lemma\nobreakspace 22.3.5\null }, there is a finite convex polyhedral partition $\mathcal C$ of $\R^n$ that refines $Y$ such that $E(\mathcal C)$ is globularly collared beyond $R+1$.

\emph{Step~3: a shear $G$ with $G(\mathcal C)$ flag-transverse and $G_*Y$ in the path component of $Y$.}
The compact pasting diagram $Y$ is $\Lambda$-tame for some $\Lambda\geq0$ (\lk{corollary.24.1.15}{Corollary\nobreakspace 24.1.15\null }).
Apply \lk{lemma.22.3.9}{Lemma\nobreakspace 22.3.9\null } to the affine hulls $\operatorname{aff}(\tau)$ with $\tau\in\mathcal C$.
Since $\nu(\id)=0$, we may choose $G\in U_n^-$ such that $\nu(G)(1+\Lambda)<1$ and
\[
  \mathcal K:=\{G(\tau):\tau\in\mathcal C\}
\]
is flag-transverse.
By \lk{lemma.22.3.8}{Lemma\nobreakspace 22.3.8\null }, $X':=G_*Y$ is a compact pasting diagram and there is a path in $\PastR{n}_0$ from $Y$ to $X'$.
By \lk{lemma.22.3.7}{Lemma\nobreakspace 22.3.7\null }\lk{section*.2586}{\textup{{\textup  {(ii)}}\null }}--\lk{section*.2587}{\textup{{\textup  {(iii)}}\null }}, $X'$ is globularly collared.

\emph{Step~4: $E(\mathcal K)\to X'$ is a spatial coarsening in $\Past(\FlagR{n})$.}
Since $G$ is a linear isomorphism, $\mathcal K$ is a finite convex polyhedral partition that refines $X'$, and $E(\mathcal K)=G_*E(\mathcal C)$.
By \lk{lemma.22.3.7}{Lemma\nobreakspace 22.3.7\null }\lk{section*.2586}{\textup{{\textup  {(ii)}}\null }}--\lk{section*.2587}{\textup{{\textup  {(iii)}}\null }}, $E(\mathcal K)$ is globularly collared, so its ends are translation-invariant.
Hence $E(\mathcal K)\in\Past(\FlagR{n})$ (\lk{corollary.22.2.3}{Corollary\nobreakspace 22.2.3\null }).
Every stratum of $X'$ is connected and is a union of strata of $E(\mathcal K)$, so $E(\mathcal K)\to X'$ is a spatial coarsening (\lk{definition.11.4.10}{Definition\nobreakspace 11.4.10\null }).
\end{proof}

With this theorem, the Localization Formula of Part~I no longer needs a hypothesis on the molecule.

\needspace{6\baselineskip}
\begin{corollary}[The Localization Formula for all molecules]
\label{cor:unival-localization-formula-all}
Let $n\geq0$ and $X\in\Mol_n$.
Then $X$ has a localization presentation $(r\colon A\actto X,S)$ for which the generator spaces of $A$ are finite and discrete (\lk{definition.10.3.1}{Definition\nobreakspace 10.3.1\null }).
Consequently, the Localization Formula (\lk{theorem.10.7.3}{Theorem\nobreakspace 10.7.3\null }) and its countable version (\lk{corollary.10.7.5}{Corollary\nobreakspace 10.7.5\null }) hold for~$X$.
\end{corollary}
\begin{proof}[prf:unival-localization-formula-all]
For $n=0$, we have $X\simeq c_0$ (\lk{lemma.3.1.18}{Lemma\nobreakspace 3.1.18\null }), and $(\id_X,\varnothing)$ is such a presentation.

Let $n\geq1$.
By \lk{section*.2029}{Theorem\nobreakspace 15.4.2\null \nobreakspace\textup{{\textup  {(ii)}}\null }}, $X$ is represented by a compact pasting diagram.
By \lk{theorem.22.3.10}{Theorem\nobreakspace 22.3.10\null }, we may choose this representative $X'$ such that there is a spatial coarsening $E(\mathcal K)\to X'$ from a finite flag-transverse convex polyhedral partition~$\mathcal K$.
Put $A:=\mol E(\mathcal K)$, let $r\colon A\actto X$ be the active morphism $\mol\Cyl(E(\mathcal K)\to X')$ (\lk{corollary.22.1.2}{Corollary\nobreakspace 22.1.2\null }), and let $S:=\pi_0S(E(\mathcal K),X')$ be the set of erased strata (\lk{definition.22.1.3}{Definition\nobreakspace 22.1.3\null }).
By \lk{theorem.22.1.10}{Theorem\nobreakspace 22.1.10\null }, $(r,S)$ is a localization presentation of $X$.
The finitely many strata of $E(\mathcal K)$ are convex and hence contractible, so the generator spaces of $A$ are finite and discrete (\lk{corollary.22.2.3}{Corollary\nobreakspace 22.2.3\null }).
Hence $X$ satisfies the hypothesis of \lk{theorem.10.7.3}{Theorem\nobreakspace 10.7.3\null } and \lk{corollary.10.7.5}{Corollary\nobreakspace 10.7.5\null }.
\end{proof}

\begin{example}[A refinement of the walking scalar $2$-cell]
\label{ex:unival-scalar-refinement}
Let $X\in\Past(\FlagR{2})$ be the compact pasting diagram with strata $\{0\}$ and $\R^2\setminus\{0\}$, a point in the plane.
The vertical line $\{x_1=0\}$ through this point refines $X$ to the $2$-globe $\GlobeR{2}{2}$, whose strata are two open half-planes, two open half-lines, and the point (\lk{definition.13.7.3}{Definition\nobreakspace 13.7.3\null }).
The coarsening $\GlobeR{2}{2}\to X$ erases the two half-lines, which correspond to the two generating arrows of $\mol(\GlobeR{2}{2})\simeq c_2$ (\lk{proposition.16.1.12}{Proposition\nobreakspace 16.1.12\null }, \lk{corollary.20.6.13}{Corollary\nobreakspace 20.6.13\null }).
With $S$ the set of these arrows, \lk{theorem.22.1.10}{Theorem\nobreakspace 22.1.10\null } gives $c_2[S^{-1}]\simeq\rho_2(X)$.

On the other hand, inverting both arrows of $\partial c_2$ gives $\abs{\partial c_2}$ (\lk{lemma.10.2.5}{Lemma\nobreakspace 10.2.5\null }), so \lk{lemma.10.2.4}{Lemma\nobreakspace 10.2.4\null } identifies
\[
  c_2[S^{-1}]
  \;\simeq\;
  \abs{\partial c_2}\mathop{\amalg}_{\partial c_2}c_2
  =\mathsf b_2
\]
(\lk{definition.3.6.2}{Definition\nobreakspace 3.6.2\null }, \lk{definition.3.3.1}{Definition\nobreakspace 3.3.1\null }).
Both equivalences are compatible with the marks, so $X$ represents $\mathsf b_2$.
The space $\Gen_0(\mathsf b_2)\simeq\abs{\partial c_2}\simeq S^1$ (\lk{lemma.3.6.1}{Lemma\nobreakspace 3.6.1\null }) is not discrete, and it is the homotopy type of the stratum $\R^2\setminus\{0\}$.
The molecule $\mathsf b_2$ thus has a localization presentation by the globe $c_2$, although its own generator spaces are not discrete.
\end{example}

\endgroup 
\begingroup 
\nn{}

\chapter{Automorphisms of the molecule categories}\label{chap:edict}

The only autoequivalences of the molecule categories are the cell-reversal dualities: $\Aut(\Mol_n^+)\xrightarrow{\simeq}\Aut(\Mol_n)\simeq(\Z/2)^n$, and $Z(\Mol_n^+)\simeq Z(\Mol_n)\simeq\ast$ (\lk{theorem.23.3.22}{Theorem\nobreakspace 23.3.22\null }).
By the Moduli Theorems (\lk{theorem.15.4.2}{Theorem\nobreakspace 15.4.2\null }, \lk{theorem.19.7.2}{Theorem\nobreakspace 19.7.2\null }), $\Aut(\PastR[+]{n})\simeq\Aut(\PastR{n})\simeq(\Z/2)^n$ is generated by the coordinate reflections $r_k\colon(x_1,\ldots,x_n)\mapsto(x_1,\ldots,-x_k,\ldots,x_n)$ ($1\leq k\leq n$).
For every $1\leq k\leq n$, $\mol\circ r_k\simeq(-)^{\opd{k}}\circ\mol$ (\lk{theorem.23.2.15}{Theorem\nobreakspace 23.2.15\null }).
Every autoequivalence of $\Mol_n^+$ preserves active and inert arrows, globes, atoms, and $\Theta_n$ (\lk{proposition.23.1.16}{Proposition\nobreakspace 23.1.16\null }, \lk{corollary.23.1.17}{Corollary\nobreakspace 23.1.17\null }, \lk{proposition.23.1.21}{Proposition\nobreakspace 23.1.21\null }).
Every autoequivalence of $\Mol_n^+$ is determined by its restriction to $\Theta_n$ (\lk{theorem.23.1.6}{Theorem\nobreakspace 23.1.6\null }).
The centre $Z(\Mol_n)$ is contractible (\lk{theorem.23.2.10}{Theorem\nobreakspace 23.2.10\null }).
Hence the space of equivalences $\PastR[+]{n}\xrightarrow{\simeq}\Mol_n^+$ restricting to $\mol$ on $(\PastR[+]{n})^{\Act}\simeq\PastR{n}$ is contractible (\lk{corollary.23.2.12}{Corollary\nobreakspace 23.2.12\null }).
These groups match $\Aut(\Catn{n})\simeq(\Z/2)^n$ (\lk{proposition.A.3.20}{Proposition\nobreakspace A.3.20\null }).

An autoequivalence of $\Mol_n^+$ is determined by the permutations that it induces on the pairs of faces $\sigma_a^-,\sigma_a^+\colon c_a\inertto c_n$ ($0\leq a<n$).
Every choice of $n$ permutations occurs (\lk{corollary.23.3.23}{Corollary\nobreakspace 23.3.23\null }).

This chapter relies on \lk{section.A.3}{Section\nobreakspace A.3\null } and \lk{section.A.4}{Section\nobreakspace A.4\null } of the literature appendix.

\section{Globular rigidity and intrinsic structure of \texorpdfstring{$\Mol_n^+$}{Mol\_n+}}\label{sec:edict-rigidity-automorphisms}

Every autoequivalence of $\Mol_n^+$ preserves and reflects inert arrows, globes, atoms, and $\Theta_n$ (\lk{proposition.23.1.16}{Proposition\nobreakspace 23.1.16\null }, \lk{corollary.23.1.17}{Corollary\nobreakspace 23.1.17\null }, \lk{proposition.23.1.21}{Proposition\nobreakspace 23.1.21\null }).
Restriction to $\Theta_n$ identifies $\Aut^{\Inert}_\Theta(\Mol_n^+)$ with $(\Z/2)^n$ (\lk{theorem.23.1.6}{Theorem\nobreakspace 23.1.6\null }).

\begin{notation}[Globes, terminal molecules, and boundary scalars]
\label{not:edict-globes}
Let $m\geq0$.
For $0\leq k\leq m$, we write $c_k\in\Mol_m^+$ for $(\walkingid^{m-k})^*c_k$ when the ambient dimension $m$ is clear from context, and write $(\walkingid^{m-k})^*c_k$ explicitly whenever comparing dimensions.
Write $\tau_m=(\walkingid^m)^*c_0$ for the terminal object of $\Mol_m$ when the ambient dimension $m$ must be visible (as in $\partial\tau_m$).
For $k\geq1$, write $\mathsf b_k=\At(\partial\tau_k)\in\Mol_k$.
\end{notation}

For $k\geq2$, $\mathsf b_k$ is the walking scalar $k$-cell of \lk{definition.3.6.2}{Definition\nobreakspace 3.6.2\null } and \lk{example.3.6.3}{Example\nobreakspace 3.6.3\null }; for $k=1$, $\mathsf b_1=c_1$.

\begin{notation}[Automorphism groups, centres, and restriction maps]
\label{not:edict-automorphism-groups}
For an $\infty$-category $\cC$, write $\Aut(\cC)\subseteq\Fun(\cC,\cC)^{\simeq}$ for the $\infty$-group of autoequivalences, $\Aut_0(\cC)$ for its identity component, and $Z(\cC)=\Aut_{\Fun(\cC,\cC)}(\id_{\cC})$ for the \emph{centre} of $\cC$.
Let $n\geq0$.
For $\cC\in\{\Theta_n,\Mol_n^+\}$, write $\Aut^{\Inert}(\cC)\subseteq\Aut(\cC)$ for the union of path components of autoequivalences preserving and reflecting inert morphisms.
Write $\Aut^{\Inert}_\Theta(\Mol_n^+)\subseteq\Aut^{\Inert}(\Mol_n^+)$ for the union of path components of those autoequivalences that carry the replete full subcategory $\Theta_n\hookrightarrow\Mol_n^+$ onto itself (\lk{section*.776}{Proposition\nobreakspace 7.3.15\null \nobreakspace\textup{{\textup  {(iii)}}\null }}).
Write
\begin{equations*}[rL]
  \operatorname{res}_\Theta&\colon\Aut^{\Inert}_\Theta(\Mol_n^+)\longrightarrow\Aut^{\Inert}(\Theta_n),\\
  \operatorname{res}_{\Theta^{\Act}}&\colon\Aut^{\Inert}(\Theta_n)\longrightarrow\Aut(\Theta_n^{\Act}),\\
  \operatorname{res}_{\Act}&\colon\Aut^{\Inert}(\Mol_n^+)\longrightarrow\Aut(\Mol_n)
\end{equations*}
for the three restriction maps.
\end{notation}

\begin{proposition}[{Autoequivalences of $\Theta_n$ preserve active and inert maps, \cite[{Proposition~4.5.4}]{AGG15}}]
\label{src:edict-agg15-theta-act-inert}
For every $n\geq0$, every autoequivalence of Joyal's category $\Theta_n$ preserves and reflects active and inert morphisms.
\end{proposition}
\begin{proof}[prf:edict-theta-act-inert]
By \lk{proposition.A.3.14}{Proposition\nobreakspace A.3.14\null }, the group is generated by the cell reversals $\opd{k}$ for $1\leq k\leq n$.
Each generator preserves active and inert arrows by \lk{section*.358}{Proposition\nobreakspace 4.2.2\null \nobreakspace\textup{{\textup  {(ii)}}\null }}, and reflects them because it is an involution.
\end{proof}

Since $\Theta_n$ is a $1$-category whose objects have trivial automorphism groups (\lk{proposition.A.3.16}{Proposition\nobreakspace A.3.16\null }), every autoequivalence of $\Theta_n$ has no nontrivial natural automorphisms, so \lk{proposition.23.1.3}{Proposition\nobreakspace 23.1.3\null } and \lk{proposition.A.3.14}{Proposition\nobreakspace A.3.14\null } give an equivalence of discrete $\infty$-groups $(\Z/2)^n\xrightarrow{\simeq}\Aut^{\Inert}(\Theta_n)=\Aut(\Theta_n)$.

\begin{lemma}[Autoequivalences of $\Theta_n$ are detected on active morphisms]
\label{lem:edict-active-restriction-injective}
For every $n\geq0$, the restriction map (\lk{notation.23.1.2}{Notation\nobreakspace 23.1.2\null })
\[
  \operatorname{res}_{\Theta^{\Act}}\colon\Aut^{\Inert}(\Theta_n)\longmono\Aut(\Theta_n^{\Act})
\]
is an injection of discrete $\infty$-groups.
\end{lemma}
\begin{proof}[prf:edict-active-restriction-injective]
For $n=0$, $\Theta_0=\Theta_0^{\Act}=\{\bullet\}$ and the claim is trivial; assume $n\geq1$.
By \lk{proposition.A.3.16}{Proposition\nobreakspace A.3.16\null }, \lk{proposition.23.1.3}{Proposition\nobreakspace 23.1.3\null }, and \lk{proposition.A.3.14}{Proposition\nobreakspace A.3.14\null }, $\Aut^{\Inert}(\Theta_n)=\Aut(\Theta_n)\simeq(\Z/2)^n$ is discrete and generated by $\opd{1},\ldots,\opd{n}$.
Since $\Theta_n^{\Act}$ is a wide subcategory of the $1$-category $\Theta_n$, its objects have trivial automorphism groups (\lk{proposition.A.3.16}{Proposition\nobreakspace A.3.16\null }), so every natural automorphism of an autoequivalence of $\Theta_n^{\Act}$ is the identity; hence $\Aut(\Theta_n^{\Act})$ is $0$-truncated.

For $1\leq k\leq n$, let $r_{k-1,k}^+=(\id_{c_k},\sigma_{k-1}^+\walkingid)$ and $r_{k-1,k}^-=(\sigma_{k-1}^-\walkingid,\id_{c_k})$ be the two unit projections $c_k\amalg_{c_{k-1}}c_k\to c_k$ (\lk{notation.1.1.10}{Notation\nobreakspace 1.1.10\null }).
They are active, because $r_{k-1,k}^\pm\circ\nabla_{k-1,k}=\id_{c_k}$ and $\nabla_{k-1,k}$ is active (\lk{section*.66}{Proposition\nobreakspace 1.1.28\null \nobreakspace\textup{{\textup  {(iii)}}\null }\nobreakspace\textup{{\textup  {(d)}}\null }}, \lk{section*.86}{Proposition\nobreakspace 1.2.15\null \nobreakspace\textup{{\textup  {(iv)}}\null }}).
They are distinct, because $r_{k-1,k}^\pm\circ\mathrm{in}_1\circ\sigma_{k-1}^+=\sigma_{k-1}^\pm$ (\lk{section*.64}{Proposition\nobreakspace 1.1.28\null \nobreakspace\textup{{\textup  {(iii)}}\null }\nobreakspace\textup{{\textup  {(b)}}\null }}).
Consider the active morphism
\[
  (\walkingid^{n-k})^*(r_{k-1,k}^+)\colon(\walkingid^{n-k})^*(c_k\amalg_{c_{k-1}}c_k)\actto(\walkingid^{n-k})^*c_k
\]
in $\Theta_n^{\Act}$.
By \lk{proposition.4.2.2}{Proposition\nobreakspace 4.2.2\null }\lk{section*.357}{\textup{{\textup  {(i)}}\null }}, \lk{section*.359}{\textup{{\textup  {(iii)}}\null }}, $\opd{i}$ fixes $(\walkingid^{n-k})^*(r_{k-1,k}^+)$ for $i\neq k$, while $\opd{k}$ sends it to $(\walkingid^{n-k})^*(r_{k-1,k}^-)\neq(\walkingid^{n-k})^*(r_{k-1,k}^+)$.
For $S\subseteq\{1,\ldots,n\}$, let $\opd{S}$ be the composite of the $\opd{k}$ with $k\in S$.
If $S\neq\varnothing$, pick $k\in S$; then $\opd{S}$ moves $(\walkingid^{n-k})^*(r_{k-1,k}^+)$.
Hence $\operatorname{res}_{\Theta^{\Act}}$ is injective.
\end{proof}

\begin{lemma}[Autoequivalences of $\Mol_n^+$ over the identity of $\Theta_n$ form a contractible space]
\label{lem:edict-theta-fibre-contractible}
For every $n\geq0$, the homotopy fibre $F_\Theta=\fib_{\id_{\Theta_n}}(\operatorname{res}_\Theta)$ (\lk{notation.23.1.2}{Notation\nobreakspace 23.1.2\null }) is contractible.
\end{lemma}
\begin{proof}[prf:edict-theta-fibre-contractible]
For $n=0$, $\Mol_0^+=\Theta_0\simeq\{\bullet\}$ (\lk{convention.7.1.47}{Convention\nobreakspace 7.1.47\null }) and the claim is trivial; assume $n\geq1$.

\emph{Step~1: for every $\alpha\in F_\Theta$, $\alpha^*$ restricts to an autoequivalence of $\Seg(\Mol_n^+)$.}
Let $\alpha\in F_\Theta$.
Because $\alpha$ preserves and reflects $\Inert$ (\lk{notation.23.1.2}{Notation\nobreakspace 23.1.2\null }), its inverse also preserves $\Inert$, so $\alpha$ preserves $\Act={}^\perp\Inert$ (\lk{theorem.7.1.41}{Theorem\nobreakspace 7.1.41\null }) and functorial inert images $\im_Z$ (\lk{lemma.1.3.3}{Lemma\nobreakspace 1.3.3\null }).
By \lk{definition.7.4.2}{Definition\nobreakspace 7.4.2\null }, every binary composite cocone of $T=Q\circ_i P$ ($0\leq i<n$) in $\Mol_n^+$ is $\im_T(h\circ\sigma)$ for the globular inert span $\sigma=(c_n\leftarrowtail c_i\inertto c_n)$ in $W=c_n\amalg_{c_i}c_n\in\Theta_n$ and an active $h\colon W\actto T$.
Since $\alpha$ fixes $\Theta_n$ and carries $h$ to an active map $\alpha(h)\colon W\actto\alpha(T)$ (\lk{section*.277}{Theorem\nobreakspace 3.2.3\null \nobreakspace\textup{{\textup  {(iii)}}\null }}), $\alpha$ preserves binary composite cocones, so $\alpha^*$ restricts to an autoequivalence of $\Seg(\Mol_n^+)$ (\lk{definition.7.4.2}{Definition\nobreakspace 7.4.2\null }).

\emph{Step~2: a lift $\tilde\theta\colon F_\Theta\to\mathcal A_n$ into the realization fibre.}
Consider the functor $\mathcal R_n\colon\Catn{n}\to\PSh(\Mol_n^+)$ given by $\mathcal R_n(D)(X)=\Map_{\Catn{n}}(\rho_n X,D)$ (\lk{construction.7.1.44}{Construction\nobreakspace 7.1.44\null }).
For every $D\in\Catn{n}$ and binary composite cocone $P\leftarrowtail R\inertto Q$ over $Q\circ_i P$ in $\Mol_n^+$, $\rho_n$ sends it to the pushout $P\amalg_R Q\xrightarrow{\simeq}Q\circ_i P$ in $\Catn{n}$ (\lk{definition.7.4.2}{Definition\nobreakspace 7.4.2\null }, \lk{section*.277}{Theorem\nobreakspace 3.2.3\null \nobreakspace\textup{{\textup  {(iii)}}\null }}), which $\Map_{\Catn{n}}(-,D)$ carries to a pullback in $\Spa$; hence $\mathcal R_n$ factors through $\Seg(\Mol_n^+)$.
Let $\mathrm{act}\colon F_\Theta\times\Mol_n^+\to\Mol_n^+$ be the evaluation $(\alpha,X)\mapsto\alpha(X)$, and consider the two functors
\[
  \Phi_1,\Phi_2\colon\Catn{n}\longrightarrow\Fun\bigl(F_\Theta^{\op},\PSh(\Mol_n^+)\bigr),
  \qquad
  \Phi_1(D)(\alpha)=\alpha^*\mathcal R_n(D),
  \qquad
  \Phi_2(D)(\alpha)=\mathcal R_n(D).
\]
By Step~1, both $\Phi_1$ and $\Phi_2$ take values in $\Fun(F_\Theta^{\op},\Seg(\Mol_n^+))$.
The tautological identification of $\mathrm{act}|_{F_\Theta\times\Theta_n}$ with $\pr_2\colon F_\Theta\times\Theta_n\to\Theta_n$ yields an equivalence $(-)|_{\Theta_n}\circ\Phi_1\simeq(-)|_{\Theta_n}\circ\Phi_2$ in $\Fun(\Catn{n},\Fun(F_\Theta^{\op},\Seg(\Theta_n)))$.
The restriction functor $(-)|_{\Theta_n}\colon\Seg(\Mol_n^+)\xrightarrow{\simeq}\Seg(\Theta_n)$ is an equivalence (\lk{theorem.7.4.7}{Theorem\nobreakspace 7.4.7\null }, \lk{section*.526}{Theorem\nobreakspace 5.4.1\null \nobreakspace\textup{{\textup  {(ii)}}\null }}).
Hence so is the functor $\Fun(F_\Theta^{\op},\Seg(\Mol_n^+))\to\Fun(F_\Theta^{\op},\Seg(\Theta_n))$ that it induces, and we obtain
\[
  \Phi_1\simeq\Phi_2
  \qquad\text{in }\Fun\bigl(\Catn{n},\Fun(F_\Theta^{\op},\Seg(\Mol_n^+))\bigr).
\]
Transposing to $\Fun(F_\Theta^{\op}\times(\Mol_n^+)^{\op},\Fun(\Catn{n},\Spa))$ yields
\[
  \yo_{\Catn{n}^{\op}}\circ(\rho_n\circ\mathrm{act})^{\op}\;\simeq\;\yo_{\Catn{n}^{\op}}\circ(\rho_n\circ\pr_2)^{\op},
\]
where $\yo_{\Catn{n}^{\op}}\colon\Catn{n}^{\op}\hookrightarrow\Fun(\Catn{n},\Spa)$ is the Yoneda embedding.
It takes values in small spaces, because $\Catn{n}$ is presentable and hence locally small (\lk{convention.1.1.7}{Convention\nobreakspace 1.1.7\null }), and it is fully faithful (\cite[{Theorem~8.3.3.13, \href{https://kerodon.net/tag/03NJ}{Tag\nobreakspace 03NJ}}]{Lur18}).
Because postcomposition with a fully faithful functor is fully faithful on functor $\infty$-categories (\cite[{Lemma~5.2}]{HGN17}), lifting back and passing to opposites gives an equivalence $\theta\colon\rho_n\circ\mathrm{act}\xrightarrow{\simeq}\rho_n\circ\pr_2$ in $\Fun(F_\Theta\times\Mol_n^+,\Catn{n})$.
Write
\[
  \mathcal A_n=\fib_{\rho_n}\Bigl(
    \Aut_{\CatInf}(\Mol_n^+)
    \xrightarrow{\;\rho_{n*}\;}
    \Map_{\widehat{\Cat}_\infty}(\Mol_n^+,\Catn{n})
  \Bigr)
\]
with forgetful projection $p\colon\mathcal A_n\to\Aut_{\CatInf}(\Mol_n^+)$, and let
\[
  \operatorname{fgt}\colon F_\Theta=\fib_{\id_{\Theta_n}}(\operatorname{res}_\Theta)\longrightarrow\Aut^{\Inert}_\Theta(\Mol_n^+)\longmono\Aut_{\CatInf}(\Mol_n^+)
\]
be the forgetful composite.
Adjoining $\theta$ over $F_\Theta$ defines a lift $\tilde\theta\colon F_\Theta\to\mathcal A_n$ with $p\circ\tilde\theta\simeq\operatorname{fgt}$.

\emph{Step~3: $F_\Theta\simeq\ast$.}
By \lk{section*.928}{Lemma\nobreakspace 8.5.6\null \nobreakspace\textup{{\textup  {(i)}}\null }}, $\mathcal A_n$ is contractible with basepoint $(\id_{\Mol_n^+},\id_{\rho_n})$, so $p\simeq\const_{\id_{\Mol_n^+}}$ and hence $\operatorname{fgt}\simeq p\circ\tilde\theta\simeq\const_{\id_{\Mol_n^+}}$.
Because $\Aut^{\Inert}(\Theta_n)$ is discrete (\lk{proposition.A.3.16}{Proposition\nobreakspace A.3.16\null }, \lk{proposition.23.1.3}{Proposition\nobreakspace 23.1.3\null }, \lk{proposition.A.3.14}{Proposition\nobreakspace A.3.14\null }), the inclusion $\{\id_{\Theta_n}\}\to\Aut^{\Inert}(\Theta_n)$ has $(-1)$-truncated fibres.
Pulling back along $\operatorname{res}_\Theta$ and composing with the union-of-components inclusion $\Aut^{\Inert}_\Theta(\Mol_n^+)\longmono\Aut_{\CatInf}(\Mol_n^+)$ (\lk{notation.23.1.2}{Notation\nobreakspace 23.1.2\null }) shows that $\operatorname{fgt}$ has $(-1)$-truncated fibres.
Since $(\id_{\Mol_n^+},\id_{\id_{\Theta_n}})\in F_\Theta$, the space $F_\Theta$ is nonempty.
The nullhomotopy $\operatorname{fgt}\simeq\const_{\id_{\Mol_n^+}}$ gives a section of the projection $\fib_{\id_{\Mol_n^+}}(\operatorname{fgt})\to F_\Theta$, so this fibre is nonempty, hence contractible, and $F_\Theta$ is a retract of it.
Therefore $F_\Theta\simeq\ast$.
\end{proof}

\begin{theorem}[Globular rigidity of $\Mol_n^+$]
\label{thm:edict-globular-rigidity}
Let $n\geq0$ (\lk{notation.23.1.2}{Notation\nobreakspace 23.1.2\null }).
The restriction map
\[
  \operatorname{res}_\Theta\colon\Aut^{\Inert}_\Theta(\Mol_n^+)\xrightarrow{\;\simeq\;}\Aut^{\Inert}(\Theta_n)\simeq(\Z/2)^n
\]
is an equivalence of discrete $\infty$-groups; its inverse sends the generators of $(\Z/2)^n$ to $\opd{1},\ldots,\opd{n}$.
\end{theorem}
\begin{proof}[prf:edict-globular-rigidity]
For $n=0$, $\Mol_0^+=\Theta_0\simeq\{\bullet\}$ (\lk{convention.7.1.47}{Convention\nobreakspace 7.1.47\null }) and the claim is trivial; assume $n\geq1$.
By \lk{lemma.23.1.5}{Lemma\nobreakspace 23.1.5\null }, \lk{proposition.A.3.16}{Proposition\nobreakspace A.3.16\null }, \lk{proposition.23.1.3}{Proposition\nobreakspace 23.1.3\null }, and \lk{proposition.A.3.14}{Proposition\nobreakspace A.3.14\null }, $\operatorname{res}_\Theta\colon\Aut^{\Inert}_\Theta(\Mol_n^+)\to\Aut^{\Inert}(\Theta_n)\simeq(\Z/2)^n$ is a monomorphism of discrete $\infty$-groups.
By \lk{proposition.4.2.2}{Proposition\nobreakspace 4.2.2\null }, each involution $\opd{k}$ ($1\leq k\leq n$) preserves active and inert functors, free categories, frames, and pushouts in $\Catn{n}$, hence restricts to an autoequivalence of $\Mol_n^+=\Stair(\Nest_n)$ preserving and reflecting inert arrows and carrying $\Theta_n$ onto itself; thus $\opd{k}\in\Aut^{\Inert}_\Theta(\Mol_n^+)$ with $\operatorname{res}_\Theta(\opd{k})=\opd{k}$.
Hence $\operatorname{res}_\Theta$ is surjective on $\pi_0$; being a monomorphism of discrete $\infty$-groups, it is an equivalence.
\end{proof}

We next show that every autoequivalence of $\Mol_n^+$ preserves and reflects $\Act$, $\Inert$, and $\Theta_n$ (\lk{proposition.23.1.16}{Proposition\nobreakspace 23.1.16\null }, \lk{corollary.23.1.17}{Corollary\nobreakspace 23.1.17\null }, \lk{proposition.23.1.21}{Proposition\nobreakspace 23.1.21\null }).
The proofs rely on maps out of globes and into scalars (\lk{lemma.23.1.8}{Lemma\nobreakspace 23.1.8\null }, \lk{lemma.23.1.13}{Lemma\nobreakspace 23.1.13\null }), splittings of molecules (\lk{lemma.23.1.10}{Lemma\nobreakspace 23.1.10\null }), and generator splittings of non-invertible inert arrows (\lk{lemma.23.1.14}{Lemma\nobreakspace 23.1.14\null }).

\begin{definition}[Effective dimension]
\label{def:edict-effective-dimension}
Let $n\geq0$.
The \emph{effective dimension} of $Y\in\Mol_n$ is
\[
  \dimeff(Y)=\max\bigl(\{0\}\cup\{m\in\{1,\ldots,n\}:\Gen_m(Y)\neq\varnothing\}\bigr)\in\{0,\ldots,n\}.
\]
\end{definition}

\begin{lemma}[Globes detect effective dimension]
\label{lem:edict-elementary-structure}
Let $0\leq k\leq m$ and $X\in\Mol_m$ (\lk{notation.23.1.1}{Notation\nobreakspace 23.1.1\null }, \lk{definition.23.1.7}{Definition\nobreakspace 23.1.7\null }).
The following are equivalent:
\begin{enumerate}[label=\textup{(\roman*)}]
  \item\ilb{item:edict-elementary-structure-contractibility-globe-mapping-space} $\Map_{\Mol_m}(c_k,X)\simeq\ast$;
  \item\ilb{item:edict-elementary-structure-nonemptiness-globe-mapping-space} $\Map_{\Mol_m}(c_k,X)\neq\varnothing$;
  \item\ilb{item:edict-elementary-structure-essential-image-iterated-identities} $X$ lies in the essential image of $(\walkingid^{m-k})^*\colon\Mol_k\hookrightarrow\Mol_m$;
  \item\ilb{item:edict-elementary-structure-upper-dimension-bound} $\dimeff(X)\leq k$, that is, $\Gen_r(X)=\varnothing$ for all $k<r\leq m$.
\end{enumerate}
In particular, $\Gen_r(X)=\varnothing$ for all $1\leq r\leq m$ if and only if $X\simeq\tau_m=c_0$.
\end{lemma}
\begin{proof}[prf:edict-elementary-structure]
Iterating \lk{section*.278}{Theorem\nobreakspace 3.2.3\null \nobreakspace\textup{{\textup  {(iv)}}\null }} shows that the functor
\[
  (\walkingid^{m-k})^*\colon\Mol_k\hookrightarrow\Mol_m
\]
is a fully faithful cosieve inclusion with initial object $c_k$.
Hence \lk{section*.2597}{\textup{{\textup  {(i)}}\null }}$\;\Rightarrow\;$\lk{section*.2598}{\textup{{\textup  {(ii)}}\null }}$\;\Rightarrow\;$\lk{section*.2599}{\textup{{\textup  {(iii)}}\null }}$\;\Rightarrow\;$\lk{section*.2597}{\textup{{\textup  {(i)}}\null }}.
Induction on $m-k\geq0$ via \lk{proposition.3.2.5}{Proposition\nobreakspace 3.2.5\null } gives \lk{section*.2599}{\textup{{\textup  {(iii)}}\null }}$\;\Leftrightarrow\;$\lk{section*.2600}{\textup{{\textup  {(iv)}}\null }}.
For $k=0$, $\Mol_0\simeq\{\bullet\}$ (\lk{lemma.3.1.18}{Lemma\nobreakspace 3.1.18\null }) gives the final clause.
\end{proof}

\begin{lemma}[Interchange of molecules]
\label{lem:edict-interchange}
Let $0\leq i<d<m$, and let $P_1,P_2,Q_1,Q_2\in\Mol_m$ be molecules for which the composites $P_2\circ_dP_1$, $Q_2\circ_dQ_1$, and $(Q_2\circ_dQ_1)\circ_i(P_2\circ_dP_1)$ are defined (\lk{definition.3.2.4}{Definition\nobreakspace 3.2.4\null }).
Then
\[
  (Q_2\circ_dQ_1)\circ_i(P_2\circ_dP_1)\;\simeq\;(Q_2\circ_iP_2)\circ_d(Q_1\circ_iP_1).
\]
\end{lemma}
\begin{proof}[prf:edict-interchange]
The globular sum
\[
  G=(c_m\mathop{\amalg}_{c_d}c_m)\mathop{\amalg}_{c_i}(c_m\mathop{\amalg}_{c_d}c_m)\in\Theta_m
\]
is a pushout of free categories (\lk{lemma.5.3.18}{Lemma\nobreakspace 5.3.18\null }, \lk{section*.277}{Theorem\nobreakspace 3.2.3\null \nobreakspace\textup{{\textup  {(iii)}}\null }}).
By \lk{section*.275}{Theorem\nobreakspace 3.2.3\null \nobreakspace\textup{{\textup  {(i)}}\null }}, the four molecules with their gluings determine one molecule $\Gamma\in\Mol(G)$, and by \lk{definition.3.2.4}{Definition\nobreakspace 3.2.4\null }, each side is the restriction of $\Gamma$ along a functor $c_m\to G$.
These two functors are $m$-cells of the strict $m$-category $G$ (\lk{section*.50}{Proposition\nobreakspace 1.1.21\null \nobreakspace\textup{{\textup  {(i)}}\null }}), and they agree by strict interchange.
\end{proof}

\begin{lemma}[Atoms are indecomposable; other molecules split]
\label{lem:edict-molecule-splittings}
Let $m\geq1$.
\begin{enumerate}[label=\textup{(\roman*)}]
  \item\ilb{item:edict-molecule-splittings-atomic-composite-has-identity-factor}
    If $A\in\Mol_m$ is an $m$-atom and $A\simeq Y\circ_i X$ with $0\leq i<m$, then either $X\in(\walkingid^{m-i})^*\Mol_i$ and $Y\simeq A$, or $Y\in(\walkingid^{m-i})^*\Mol_i$ and $X\simeq A$.
  \item\ilb{item:edict-molecule-splittings-splitting-non-atomic-one-top-generator}
    If $X\in\Mol_m$ satisfies $\#\Gen_m(X)=1$, then either $X$ is an $m$-atom, or there exist $0\leq i\leq m-2$, $U\in\Mol_{m-1}\setminus(\walkingid^{m-1-i})^*\Mol_i$, and $X_1\in\Mol_m$ with $\#\Gen_m(X_1)=1$ such that $X\simeq\walkingid^*U\circ_i X_1$ or $X\simeq X_1\circ_i\walkingid^*U$.
  \item\ilb{item:edict-molecule-splittings-splitting-several-top-generators}
    If $X\in\Mol_m$ satisfies $\#\Gen_m(X)\geq2$, then there exist $X_1,X_2\in\Mol_m$ with $\#\Gen_m(X_1)\geq1$, $\#\Gen_m(X_2)\geq1$, and $\partial_{m-1}^+X_1\simeq\partial_{m-1}^-X_2$ such that $X\simeq X_2\circ_{m-1}X_1$.
\end{enumerate}
\end{lemma}
\begin{proof}[prf:edict-molecule-splittings]
\emph{Assertion~\lk{section*.2603}{\textup{{\textup  {(i)}}\null }}.}
Since $\#\Gen_m(X)+\#\Gen_m(Y)=1$, one of $\Gen_m(X)$ and $\Gen_m(Y)$ is empty and the other has cardinality~$1$.
Applying the duality $\opd{i+1}$ (\lk{section*.359}{Proposition\nobreakspace 4.2.2\null \nobreakspace\textup{{\textup  {(iii)}}\null }}), which exchanges the two factors of $\circ_i$ and preserves atoms and $(\walkingid^{m-i})^*\Mol_i$, we may assume $\Gen_m(X)=\varnothing$ and $\#\Gen_m(Y)=1$.
The generator support $A_e\xrightarrow{\simeq}A$ of the unique $m$-generator $e\in\Gen_m(A)$ (\lk{proposition.3.3.4}{Proposition\nobreakspace 3.3.4\null }, \lk{notation.3.3.5}{Notation\nobreakspace 3.3.5\null }) factors through the inert inclusion $Y\inertto Y\circ_i X=A$.
For every $i<r\leq m$, $\Gen_r(A)\simeq\Gen_r(X)\amalg\Gen_r(Y)$ (\lk{lemma.2.1.7}{Lemma\nobreakspace 2.1.7\null }).
Since $\Gen_r(A_e)\xrightarrow{\simeq}\Gen_r(A)$ factors through $\Gen_r(Y)$, this forces $\Gen_r(X)=\varnothing$.
Hence $X\in(\walkingid^{m-i})^*\Mol_i$ by \lk{lemma.23.1.8}{Lemma\nobreakspace 23.1.8\null }, and $Y\simeq A$ by unitality (\lk{section*.62}{Proposition\nobreakspace 1.1.28\null \nobreakspace\textup{{\textup  {(iii)}}\null }}, \lk{lemma.1.1.33}{Lemma\nobreakspace 1.1.33\null }).

\emph{Assertion~\lk{section*.2604}{\textup{{\textup  {(ii)}}\null }}.}
We induct on the generation of $X\in\Mol_m$ (\lk{theorem.3.3.7}{Theorem\nobreakspace 3.3.7\null }).
If $X$ is an $m$-atom, there is nothing to prove; otherwise $X=Y\circ_i Z$ with $0\leq i<m$ and $\#\Gen_m(Y)+\#\Gen_m(Z)=1$.
The duality $\opd{i+1}$ exchanges the two orders of composition in the conclusion (\lk{section*.359}{Proposition\nobreakspace 4.2.2\null \nobreakspace\textup{{\textup  {(iii)}}\null }}), so we may assume $\Gen_m(Y)=\varnothing$ and $\#\Gen_m(Z)=1$.
By \lk{lemma.23.1.8}{Lemma\nobreakspace 23.1.8\null }, $Y\simeq\walkingid^*U$ for some $U\in\Mol_{m-1}$.
If $i=m-1$ or $U\in(\walkingid^{m-1-i})^*\Mol_i$, then unitality (\lk{section*.62}{Proposition\nobreakspace 1.1.28\null \nobreakspace\textup{{\textup  {(iii)}}\null }}, \lk{lemma.1.1.33}{Lemma\nobreakspace 1.1.33\null }) gives $X\simeq Z$, and the induction hypothesis applies.
Otherwise $0\leq i\leq m-2$, which is the asserted splitting.

\emph{Assertion~\lk{section*.2605}{\textup{{\textup  {(iii)}}\null }}.}
We induct on the generation of $X\in\Mol_m$ (\lk{theorem.3.3.7}{Theorem\nobreakspace 3.3.7\null }); since $\#\Gen_m(X)\geq2$, $X$ is a binary composite $Y\circ_i Z$ with $0\leq i<m$ and $\#\Gen_m(Y)+\#\Gen_m(Z)\geq2$.
\begin{enumerate}[label=\textup{(\alph*)}]
  \item If $\#\Gen_m(Y)\geq1$ and $\#\Gen_m(Z)\geq1$ and $i=m-1$, then $X=Y\circ_{m-1}Z$ is the splitting.
  \item If $\#\Gen_m(Y)\geq1$ and $\#\Gen_m(Z)\geq1$ and $i<m-1$, then unitality (\lk{lemma.1.1.33}{Lemma\nobreakspace 1.1.33\null }) and interchange (\lk{lemma.23.1.9}{Lemma\nobreakspace 23.1.9\null }) give the splitting
  \[
    Y\circ_i Z\;\simeq\;\bigl(Y\circ_i\walkingid^*\partial_{m-1}^+Z\bigr)\circ_{m-1}\bigl(\walkingid^*\partial_{m-1}^-Y\circ_i Z\bigr).
  \]
  \item If $\Gen_m(Y)=\varnothing$, then $Y\simeq\walkingid^*U$ by \lk{lemma.23.1.8}{Lemma\nobreakspace 23.1.8\null }, and $Z\simeq Z_2\circ_{m-1}Z_1$ by induction.
  For $i=m-1$, associativity gives $X\simeq(Y\circ_{m-1}Z_2)\circ_{m-1}Z_1$.
  For $i<m-1$, we have $\walkingid^*U\simeq\walkingid^*U\circ_{m-1}\walkingid^*U$, and interchange gives $X\simeq(\walkingid^*U\circ_i Z_2)\circ_{m-1}(\walkingid^*U\circ_i Z_1)$.
  \item If $\Gen_m(Z)=\varnothing$, then $Z\simeq\walkingid^*U$ by \lk{lemma.23.1.8}{Lemma\nobreakspace 23.1.8\null }, and $Y\simeq Y_2\circ_{m-1}Y_1$ by induction.
  For $i=m-1$, associativity gives $X\simeq Y_2\circ_{m-1}(Y_1\circ_{m-1}Z)$.
  For $i<m-1$, interchange gives in the same way $X\simeq(Y_2\circ_i\walkingid^*U)\circ_{m-1}(Y_1\circ_i\walkingid^*U)$.\qedhere
\end{enumerate}
\end{proof}

\begin{lemma}[Cuts with an identity factor]
\label{lem:edict-identity-cuts}
Let $0\leq i<m$, and let $X\in\Mol_m$ with mark $p\colon c_m\actto X$.
Regard $\Cut_i(X)$ as the space of pairs $(Y_1,Y_2)\in\Mol_m\times_{\Mol_i}\Mol_m$ with an equivalence $Y_2\circ_iY_1\simeq X$ (\lk{definition.3.5.7}{Definition\nobreakspace 3.5.7\null }, \lk{section*.277}{Theorem\nobreakspace 3.2.3\null \nobreakspace\textup{{\textup  {(iii)}}\null }}, \lk{lemma.3.2.2}{Lemma\nobreakspace 3.2.2\null }).
\begin{enumerate}[label=\textup{(\roman*)}]
  \item\ilb{item:edict-identity-cuts-first}
    The cuts with $Y_1\in(\walkingid^{m-i})^*\Mol_i$ form a contractible component of $\Cut_i(X)$.
    It contains $p\circ r_{i,m}^-$, whose pair is $\bigl((\walkingid^{m-i})^*\partial_i^-X,\,X\bigr)$.
  \item\ilb{item:edict-identity-cuts-second}
    The cuts with $Y_2\in(\walkingid^{m-i})^*\Mol_i$ form a contractible component of $\Cut_i(X)$.
    It contains $p\circ r_{i,m}^+$, whose pair is $\bigl(X,\,(\walkingid^{m-i})^*\partial_i^+X\bigr)$.
  \item\ilb{item:edict-identity-cuts-distinct}
    If $X\notin(\walkingid^{m-i})^*\Mol_i$, then these two components are distinct.
\end{enumerate}
\end{lemma}
\begin{proof}[prf:edict-identity-cuts]
Put $u=\walkingid^{m-i}\colon c_m\actto c_i$, $M=\Map(c_m,X)$, and $N=\Map(c_i,X)$.
For a cut $a\colon c_m\amalg_{c_i}c_m\to X$, the molecule $Y_j$ is the marked support of the cell $a\circ\mathrm{in}_j$ (\lk{lemma.3.1.5}{Lemma\nobreakspace 3.1.5\null }).
Since $u^*\colon\Mol_i\to\Mol_m$ precomposes marks with the active functor $u$ (\lk{section*.278}{Theorem\nobreakspace 3.2.3\null \nobreakspace\textup{{\textup  {(iv)}}\null }}), $Y_j\in u^*\Mol_i$ if and only if $a\circ\mathrm{in}_j$ factors through $u$.

\emph{Assertion~\lk{section*.2607}{\textup{{\textup  {(i)}}\null }}.}
The map $u^*\colon N\to M$ is a monomorphism (\lk{section*.60}{Proposition\nobreakspace 1.1.28\null \nobreakspace\textup{{\textup  {(i)}}\null }}).
Hence the functors $c_m\amalg_{c_i}c_m\to X$ whose first cell factors through $u$ form the union of components (\lk{section*.50}{Proposition\nobreakspace 1.1.21\null \nobreakspace\textup{{\textup  {(i)}}\null }}, \lk{lemma.1.1.5}{Lemma\nobreakspace 1.1.5\null })
\[
  H=N\mathop{\times}_NM\;\subseteq\;M\mathop{\times}_NM\;\simeq\;\Map(c_m\mathop{\amalg}_{c_i}c_m,X),
\]
where $N\to N$ is the identity because $u\circ\sigma_i^+=\id_{c_i}$ (\lk{section*.64}{Proposition\nobreakspace 1.1.28\null \nobreakspace\textup{{\textup  {(iii)}}\null }\nobreakspace\textup{{\textup  {(b)}}\null }}).
The projection $\mathrm{in}_2^*\colon H\to M$ is therefore an equivalence, with inverse $(r_{i,m}^-)^*\colon y\mapsto(y\circ\sigma_i^-\circ u,\,y)$ (\lk{notation.1.1.10}{Notation\nobreakspace 1.1.10\null }).
Since $\nabla_{i,m}^*\circ(r_{i,m}^-)^*=\id_M$ (\lk{section*.66}{Proposition\nobreakspace 1.1.28\null \nobreakspace\textup{{\textup  {(iii)}}\null }\nobreakspace\textup{{\textup  {(d)}}\null }}), the map $\nabla_{i,m}^*\colon H\to M$ is an equivalence too, and its fibre over $p$ is contractible.
This fibre is the asserted set of cuts and contains $p\circ r_{i,m}^-$, whose cells $p\circ\sigma_i^-\circ u$ and $p$ have marked supports $u^*\partial_i^-X$ and $X$ (\lk{definition.3.1.10}{Definition\nobreakspace 3.1.10\null }).

\emph{Assertion~\lk{section*.2608}{\textup{{\textup  {(ii)}}\null }}.}
Apply~\lk{section*.2607}{\textup{{\textup  {(i)}}\null }} to $X^{\opd{i+1}}$.
The duality $\opd{i+1}$ exchanges the two factors of $\circ_i$, the projections $r_{i,m}^-$ and $r_{i,m}^+$, and the faces $\partial_i^-$ and $\partial_i^+$ (\lk{section*.357}{Proposition\nobreakspace 4.2.2\null \nobreakspace\textup{{\textup  {(i)}}\null }}, \lk{section*.359}{Proposition\nobreakspace 4.2.2\null \nobreakspace\textup{{\textup  {(iii)}}\null }}).

\emph{Assertion~\lk{section*.2609}{\textup{{\textup  {(iii)}}\null }}.}
If the two components coincide, then the second factor $X$ of $p\circ r_{i,m}^-$ lies in $u^*\Mol_i$.
\end{proof}

\begin{lemma}[Atoms are the molecules with only trivial cuts]
\label{lem:edict-atoms-by-cuts}
Let $m\geq1$ and $X\in\Mol_m$.
Then $X$ is an $m$-atom if and only if $X\notin\walkingid^*\Mol_{m-1}$ and
\[
  \Map_{\Mol_m}(c_m\circ_i c_m,X)\;\simeq\;\Cut_i(X)\;\simeq\;S^0
\]
for every $0\leq i<m$.
\end{lemma}
\begin{proof}[prf:edict-atoms-by-cuts]
Since $c_m\circ_i c_m=(c_m\amalg_{c_i}c_m,\nabla_{i,m})$ (\lk{definition.3.2.4}{Definition\nobreakspace 3.2.4\null }), the space $\Map_{\Mol_m}(c_m\circ_i c_m,X)$ is the fibre $\Cut_i(X)$ of $\nabla_{i,m}^*$ over the mark of $X$ (\lk{definition.3.1.1}{Definition\nobreakspace 3.1.1\null }, \lk{definition.3.5.7}{Definition\nobreakspace 3.5.7\null }).

\emph{\textup{($\Rightarrow$)}}
Suppose $X$ is an $m$-atom, and fix $0\leq i<m$.
Then $\#\Gen_m(X)=1$, so $X\notin\walkingid^*\Mol_{m-1}$ (\lk{proposition.3.2.5}{Proposition\nobreakspace 3.2.5\null }).
By \lk{section*.2603}{Lemma\nobreakspace 23.1.10\null \nobreakspace\textup{{\textup  {(i)}}\null }}, every $(Y_1,Y_2)\in\Cut_i(X)$ has a factor in $(\walkingid^{m-i})^*\Mol_i$.
Hence $\Cut_i(X)$ is the union of the two components of \lk{lemma.23.1.11}{Lemma\nobreakspace 23.1.11\null }, which are contractible and distinct.

\emph{\textup{($\Leftarrow$)}}
Suppose $X\notin\walkingid^*\Mol_{m-1}$ and $\Cut_i(X)\simeq S^0$ for every $0\leq i<m$.
Then the two components of \lk{lemma.23.1.11}{Lemma\nobreakspace 23.1.11\null } exhaust $\Cut_i(X)$, so every $i$-cut of $X$ has a factor in $(\walkingid^{m-i})^*\Mol_i$.
Moreover, $\#\Gen_m(X)\geq1$ (\lk{proposition.3.2.5}{Proposition\nobreakspace 3.2.5\null }).
\begin{enumerate}[label=\textup{(\alph*)}]
  \item If $\#\Gen_m(X)\geq2$, then \lk{section*.2605}{Lemma\nobreakspace 23.1.10\null \nobreakspace\textup{{\textup  {(iii)}}\null }} gives an $(m-1)$-cut of $X$ both of whose factors have top generators, a contradiction.
  \item If $\#\Gen_m(X)=1$ and $X$ is not an $m$-atom, then \lk{section*.2604}{Lemma\nobreakspace 23.1.10\null \nobreakspace\textup{{\textup  {(ii)}}\null }} gives $0\leq i\leq m-2$ and an $i$-cut of $X$ with factors $\walkingid^*U\notin(\walkingid^{m-i})^*\Mol_i$ and $X_1$ with $\#\Gen_m(X_1)=1$, a contradiction.
\end{enumerate}
Hence $X$ is an $m$-atom.
\end{proof}

\begin{lemma}[Maps to the walking scalar $m$-cell count top generators]
\label{lem:edict-scalar-counts-generators}
Let $m\geq1$ and $X\in\Mol_m$ (\lk{notation.23.1.1}{Notation\nobreakspace 23.1.1\null }).
Sending a morphism $f\colon X\to\mathsf b_m$ in $\Mol_m$ to the unique top generator $e\in\Gen_m(X)$ whose image $f(\gamma(e))\in\Map(c_m,\mathsf b_m)$ is not an identity cell induces an equivalence of finite discrete sets
\[
  \Map_{\Mol_m}(X,\mathsf b_m)\xrightarrow{\;\simeq\;}\Gen_m(X).
\]
\end{lemma}
\begin{proof}[prf:edict-scalar-counts-generators]
We induct on the generation of $X\in\Mol_m$ (\lk{theorem.3.3.7}{Theorem\nobreakspace 3.3.7\null }).
\begin{enumerate}[label=\textup{(\alph*)}]
  \item If $X\in\walkingid^*\Mol_{m-1}$, then $\Map_{\Mol_m}(X,\mathsf b_m)=\varnothing=\Gen_m(X)$ (\lk{section*.278}{Theorem\nobreakspace 3.2.3\null \nobreakspace\textup{{\textup  {(iv)}}\null }}).
  \item If $X=\At(\pi)$, then $\Map_{\Mol_m}(X,\mathsf b_m)\simeq\Map_{\partial\Mol_m}(\pi,\partial\tau_m)\simeq\ast=\Gen_m(X)$ (\lk{theorem.3.3.3}{Theorem\nobreakspace 3.3.3\null }, \lk{section*.276}{Theorem\nobreakspace 3.2.3\null \nobreakspace\textup{{\textup  {(ii)}}\null }}), and the unique map carries the unique top generator of $X$ to the non-identity mark of $\mathsf b_m$.
  \item If $X=Q\circ_i P$ with $0\leq i<m$, then $\Cut_i(\mathsf b_m)=\{(\mathsf b_m,\tau_m),(\tau_m,\mathsf b_m)\}$ by \lk{lemma.23.1.12}{Lemma\nobreakspace 23.1.12\null } and \lk{lemma.23.1.11}{Lemma\nobreakspace 23.1.11\null }.
  Under \lk{section*.277}{Theorem\nobreakspace 3.2.3\null \nobreakspace\textup{{\textup  {(iii)}}\null }}, a map $f\colon Q\circ_i P\to\mathsf b_m$ collapses one factor to $\tau_m$ (sending every top generator of that factor to an identity cell) and maps the other factor to $\mathsf b_m$.
  By the induction hypothesis, this yields the equivalences
  \[
    \Map_{\Mol_m}(Q\circ_i P,\mathsf b_m)
    \;\simeq\;\Map_{\Mol_m}(P,\mathsf b_m)\amalg\Map_{\Mol_m}(Q,\mathsf b_m)
    \;\xrightarrow{\;\simeq\;}\;\Gen_m(P)\amalg\Gen_m(Q)
    \;\simeq\;\Gen_m(Q\circ_i P).
    \qedhere
  \]
\end{enumerate}
\end{proof}

\begin{lemma}[A non-invertible inert arrow adds generators in a highest dimension]
\label{lem:edict-top-difference}
Let $n\geq1$, and let $j\colon X\inertto Y$ be an inert arrow in $\Mol_n^+$ that is not an equivalence.
Then there exist $d\in\{1,\ldots,n\}$ and a nonempty space $W$ such that $\Gen_k(j)\colon\Gen_k(X)\xrightarrow{\simeq}\Gen_k(Y)$ is an equivalence for all $d<k\leq n$ and $\Gen_d(Y)\simeq\Gen_d(X)\amalg W$, under which $\Gen_d(j)$ is the summand inclusion.
\end{lemma}
\begin{proof}[prf:edict-top-difference]
Represent $j$ by a substitution span $\xi=(S\xleftarrow{u}A\xrightarrow{v}X)\in\SubSpan_n$ with hole $e\in\Gen_n(S)$ and $Y\simeq\subst(\xi)$ (\lk{theorem.7.1.41}{Theorem\nobreakspace 7.1.41\null }, \lk{definition.7.1.3}{Definition\nobreakspace 7.1.3\null }, \lk{construction.7.1.5}{Construction\nobreakspace 7.1.5\null }).
If $u$ were an equivalence, then $\xi$ would be trivial (\lk{section*.660}{Proposition\nobreakspace 7.1.23\null \nobreakspace\textup{{\textup  {(i)}}\null }}), and $j$ would be the identity $s_0(X)$ (\lk{lemma.7.1.30}{Lemma\nobreakspace 7.1.30\null }).
Hence \lk{section*.318}{Lemma\nobreakspace 3.4.4\null \nobreakspace\textup{{\textup  {(ii)}}\null }} applied to $(S,e)$ gives $d\in\{1,\ldots,n\}$ and a nonempty space $W$ such that $\Gen_d(S)\simeq\Gen_d(A)\amalg W$ and $\Gen_k(u)$ is an equivalence for $d<k\leq n$.
Transport along the computad pushout $\Gen(Y)\simeq\Gen(S^-)\amalg_{\Gen(A_{<n})}\Gen(X)$ (\lk{proposition.7.1.8}{Proposition\nobreakspace 7.1.8\null }, \lk{lemma.2.1.7}{Lemma\nobreakspace 2.1.7\null }) yields the claim in both cases:
\begin{enumerate}[label=\textup{(\alph*)}]
  \item if $d=n$, then $\Gen_n(S^-)\simeq W$, so $\Gen_n(Y)\simeq\Gen_n(X)\amalg W$;
  \item if $d<n$, then $\Gen_n(S^-)=\varnothing$ and $\Gen_k(A)\xrightarrow{\simeq}\Gen_k(S^-)$ for every $d<k<n$, so $\Gen_k(j)$ is an equivalence for all $d<k\leq n$ and $\Gen_d(Y)\simeq\Gen_d(X)\amalg W$.\qedhere
\end{enumerate}
\end{proof}

\begin{corollary}[Generators detect inert equivalences]
\label{cor:edict-inert-equivalences-detected}
Let $n\geq1$.
\begin{enumerate}[label=\textup{(\roman*)}]
  \item\ilb{item:edict-inert-equivalences-detected-pi0}
    An inert arrow $h\colon U\inertto V$ in $\Mol_n^+$ is an equivalence if $\Gen_k(h)$ is a bijection on $\pi_0$ for all $1\leq k\leq n$.
  \item\ilb{item:edict-inert-equivalences-detected-realization}
    An inert arrow $h\colon U\inertto V$ in $\Mol_n^+$ is an equivalence if $\rho_n(h)$ is an equivalence in $\Catn{n}$.
  \item\ilb{item:edict-inert-equivalences-detected-cancellation}
    Let $h\colon U\inertto V$ and $h'\colon V\inertto V'$ be inert arrows in $\Mol_n^+$.
    If $h'\circ h$ is an equivalence, then $h$ and $h'$ are equivalences.
\end{enumerate}
\end{corollary}
\begin{proof}[prf:edict-inert-equivalences-detected]
\emph{Assertion~\lk{section*.2614}{\textup{{\textup  {(i)}}\null }}.}
Every set $\pi_0\Gen_k(U)$ is finite (\lk{section*.321}{Theorem\nobreakspace 3.4.7\null \nobreakspace\textup{{\textup  {(i)}}\null }}).
By \lk{lemma.23.1.14}{Lemma\nobreakspace 23.1.14\null }, an inert arrow that is not an equivalence strictly increases $\abs{\pi_0\Gen_d}$ at the integer $d$ of \lk{lemma.23.1.14}{Lemma\nobreakspace 23.1.14\null }, so it is not a bijection on $\pi_0\Gen_d$.

\emph{Assertion~\lk{section*.2615}{\textup{{\textup  {(ii)}}\null }}.}
If $\rho_n(h)$ is an equivalence, then \lk{theorem.2.6.2}{Theorem\nobreakspace 2.6.2\null } makes every $\Gen_k(h)$ an equivalence, so $h$ is an equivalence by~\lk{section*.2614}{\textup{{\textup  {(i)}}\null }}.

\emph{Assertion~\lk{section*.2616}{\textup{{\textup  {(iii)}}\null }}.}
Suppose that at least one of $h,h'$ is not an equivalence.
Let $D$ be the larger of the integers $d$ given by \lk{lemma.23.1.14}{Lemma\nobreakspace 23.1.14\null } for those of $h,h'$ that are not equivalences.
By \lk{lemma.23.1.14}{Lemma\nobreakspace 23.1.14\null }, $\Gen_D(h)$ and $\Gen_D(h')$ are each either an equivalence or a summand inclusion with nonempty complement, and at least one is the latter.
Hence $\abs{\pi_0\Gen_D(U)}<\abs{\pi_0\Gen_D(V')}$.
The generator assignment is functorial on inert maps (\lk{theorem.2.6.2}{Theorem\nobreakspace 2.6.2\null }).
An equivalence therefore induces a bijection on $\pi_0\Gen_D$, so $h'\circ h$ is not an equivalence.
\end{proof}

\begin{proposition}[Active and inert arrows of $\Mol_n^+$ are determined by its terminal object]
\label{prop:edict-active-inert-intrinsic}
Let $n\geq0$.
\begin{enumerate}[label=\textup{(\roman*)}]
  \item\ilb{item:edict-active-inert-intrinsic-terminal-object}
    $c_0=\tau_n$ is the unique terminal object of $\Mol_n^+$.
  \item\ilb{item:edict-active-inert-intrinsic-detection-maps}
    A morphism $f\colon X\to Y$ in $\Mol_n^+$ is active if and only if for every $Z\in\Mol_n^+$ and every $g\colon Y\to Z$ in $\Mol_n^+$, whenever $g\circ f$ factors through $c_0$, $g$ also factors through $c_0$.
  \item\ilb{item:edict-active-inert-intrinsic-maps-right-orthogonal-class}
    A morphism in $\Mol_n^+$ is inert if and only if it belongs to $\Act^\perp$.
\end{enumerate}
\end{proposition}
\begin{proof}[prf:edict-active-inert-intrinsic]
For $n=0$, $\Mol_0^+=\Mol_0\simeq\{\bullet\}$ (\lk{convention.7.1.47}{Convention\nobreakspace 7.1.47\null }) and all assertions are trivial; assume $n\geq1$.

\emph{Assertion~\lk{section*.2618}{\textup{{\textup  {(i)}}\null }}.}
By \lk{section*.775}{Proposition\nobreakspace 7.3.15\null \nobreakspace\textup{{\textup  {(ii)}}\null }}, $\Map_{\Mol_n^+}(X,c_0)\simeq\Map_{\Catn{n}}(X,c_0)\simeq\ast$ for every $X\in\Mol_n^+$.

\emph{Assertion~\lk{section*.2619}{\textup{{\textup  {(ii)}}\null }}.}
\emph{\textup{($\Rightarrow$)}}
Every arrow $!_X\colon X\to c_0$ is active, since $\Occ(c_0)\simeq\ast$ (\lk{theorem.7.1.41}{Theorem\nobreakspace 7.1.41\null }, \lk{proposition.7.1.42}{Proposition\nobreakspace 7.1.42\null }, \lk{section*.774}{Proposition\nobreakspace 7.3.15\null \nobreakspace\textup{{\textup  {(i)}}\null }}).
Every arrow $c_0\to Z$ is inert, since its active factor lies in the cosieve $\{c_0\}$ (\lk{lemma.23.1.8}{Lemma\nobreakspace 23.1.8\null }).
Let $h$ be a morphism of $\Mol_n^+$ with $(\Act,\Inert)$-factorization $h=j_h\circ a_h$.
By uniqueness of these factorizations (\lk{theorem.7.1.41}{Theorem\nobreakspace 7.1.41\null }), $h$ factors through $c_0$ if and only if the middle object of this factorization is $c_0$.
Hence if $f$ is active and $g\circ f$ factors through $c_0$, then $g$ also factors through $c_0$.

\emph{\textup{($\Leftarrow$)}}
Factor $f=j\circ a$ with $a\colon X\actto X'$ active and $j\colon X'\inertto Y$ inert (\lk{theorem.7.1.41}{Theorem\nobreakspace 7.1.41\null }), and suppose for contradiction that $j$ is not an equivalence.
We construct an active morphism $g\colon Y\actto(\walkingid^{n-d})^*\mathsf b_d$ ($1\leq d\leq n$) such that $g\circ f$ factors through $c_0$.

\emph{Step~1: the host $S$ of $j$ is not an $n$-atom.}
Represent $j$ by a substitution span $\xi=(S\xleftarrow{u}A\xrightarrow{v}X')\in\SubSpan_n$ with projections $\host,\ins,\subst\colon\SubSpan_n\to\Mol_n$ (\lk{definition.7.1.3}{Definition\nobreakspace 7.1.3\null }, \lk{definition.7.1.4}{Definition\nobreakspace 7.1.4\null }, \lk{construction.7.1.5}{Construction\nobreakspace 7.1.5\null }), hole $e\in\Gen_n(S)$, and $Y\simeq\subst(\xi)$ (\lk{theorem.7.1.41}{Theorem\nobreakspace 7.1.41\null }, \lk{proposition.7.1.8}{Proposition\nobreakspace 7.1.8\null }).
Suppose $S$ were an $n$-atom.
Then its unique top generator $e$ is its mark (\lk{definition.3.3.1}{Definition\nobreakspace 3.3.1\null }, \lk{proposition.3.3.4}{Proposition\nobreakspace 3.3.4\null }), so $\xi$ is trivial (\lk{section*.660}{Proposition\nobreakspace 7.1.23\null \nobreakspace\textup{{\textup  {(i)}}\null }}).
Hence $\rho_n(j)\simeq v_\xi$ is an equivalence (\lk{construction.7.1.44}{Construction\nobreakspace 7.1.44\null }, \lk{section*.660}{Proposition\nobreakspace 7.1.23\null \nobreakspace\textup{{\textup  {(i)}}\null }}), so $j$ is an equivalence (\lk{section*.2615}{Corollary\nobreakspace 23.1.15\null \nobreakspace\textup{{\textup  {(ii)}}\null }}), a contradiction.
Thus $S$ is not an $n$-atom.

\emph{Step~2: $S\simeq Q\circ_i P$ or $S\simeq P\circ_i Q$ with $e\in\Gen_n(P)$ and $i<\dimeff(Q)$.}
By \lk{lemma.23.1.10}{Lemma\nobreakspace 23.1.10\null }\lk{section*.2604}{\textup{{\textup  {(ii)}}\null }}--\lk{section*.2605}{\textup{{\textup  {(iii)}}\null }} and \lk{lemma.3.4.3}{Lemma\nobreakspace 3.4.3\null }, there exist $0\leq i<n$ and a splitting $S\simeq Q\circ_i P$ or $S\simeq P\circ_i Q$ in $\Mol_n$ such that $e\in\Gen_n(P)$ and $d=\dimeff(Q)$ satisfies $i<d\leq n$:
\begin{enumerate}[label=\textup{(\alph*)}]
  \item if $\#\Gen_n(S)\geq2$, take $i=n-1$ and $S\simeq S_2\circ_{n-1}S_1$ with $\#\Gen_n(S_1),\#\Gen_n(S_2)\geq1$ from \lk{section*.2605}{Lemma\nobreakspace 23.1.10\null \nobreakspace\textup{{\textup  {(iii)}}\null }}, and let $P$ be the factor containing $e$ and $Q$ the other factor, so $d=n$;
  \item if $\#\Gen_n(S)=1$, \lk{section*.2604}{Lemma\nobreakspace 23.1.10\null \nobreakspace\textup{{\textup  {(ii)}}\null }} gives $0\leq i\leq n-2$, $Q=\walkingid^*U$ with $U\in\Mol_{n-1}\setminus(\walkingid^{n-1-i})^*\Mol_i$, and $P\in\Mol_n$ with $\#\Gen_n(P)=1$ such that $S\simeq Q\circ_i P$ or $S\simeq P\circ_i Q$; then $\Gen_n(Q)=\varnothing$ and $i<d<n$ by \lk{lemma.23.1.8}{Lemma\nobreakspace 23.1.8\null }, so $e\in\Gen_n(P)$.
\end{enumerate}
We treat the case $S\simeq Q\circ_i P$, with the host-extension functor $\operatorname{ext}_i^{\mathrm{post}}\colon\cD_i^{\SubSpan}\to\SubSpan_n$ of \lk{construction.7.1.15}{Construction\nobreakspace 7.1.15\null } and \lk{section*.642}{Lemma\nobreakspace 7.1.16\null \nobreakspace\textup{{\textup  {(i)}}\null }}.
In the case $S\simeq P\circ_i Q$, use $\operatorname{ext}_i^{\mathrm{pre}}\colon\cD_i'^{\SubSpan}\to\SubSpan_n$ instead, exchange $\partial_i^+$ with $\partial_i^-$, and reverse every pair and every $i$-composite below.
Since $e\in\Gen_n(P)$, its generator support $u_1\colon A'\inertto P$ (\lk{proposition.3.3.4}{Proposition\nobreakspace 3.3.4\null }, \lk{notation.3.3.5}{Notation\nobreakspace 3.3.5\null }) composes with the inert pushout leg $k_P\colon P\inertto Q\circ_i P$ (\lk{section*.277}{Theorem\nobreakspace 3.2.3\null \nobreakspace\textup{{\textup  {(iii)}}\null }}) to a generator support of $e$ in $S$, so $(A',k_P\circ u_1)\simeq(A,u)$ (\lk{section*.88}{Proposition\nobreakspace 1.2.15\null \nobreakspace\textup{{\textup  {(vi)}}\null }}).
Setting $\xi_1=(P\xleftarrow{u_1}A\xrightarrow{v}X')\in\SubSpan_n$ yields $\xi\simeq\operatorname{ext}_i^{\mathrm{post}}(\xi_1,Q)$.

\emph{Step~3: a morphism $\phi\colon\xi\to\xi'$ in $\SubSpan_n$ with $\subst(\xi')\simeq(\walkingid^{n-d})^*\mathsf b_d$.}
Because $\subst\colon\SubSpan_n\to\Mol_n$ is a left fibration (\lk{theorem.7.1.20}{Theorem\nobreakspace 7.1.20\null }), the unique active arrow $!_{\subst(\xi_1)}\colon\subst(\xi_1)\actto\tau_n$ lifts to a morphism $\phi_1\colon\xi_1\to\xi'_1$ in $\SubSpan_n$ with $\subst(\xi'_1)\simeq\tau_n$.
Since $\subst(\eta(\tau_n))\simeq\tau_n$ (\lk{section*.637}{Proposition\nobreakspace 7.1.10\null \nobreakspace\textup{{\textup  {(iv)}}\null }}), both $\xi'_1$ and $\eta(\tau_n)$ are points of $\Occ(\tau_n)\simeq\ast$ (\lk{definition.7.1.21}{Definition\nobreakspace 7.1.21\null }, \lk{section*.774}{Proposition\nobreakspace 7.3.15\null \nobreakspace\textup{{\textup  {(i)}}\null }}), so $\xi'_1\simeq\eta(\tau_n)$.
By \lk{lemma.23.1.8}{Lemma\nobreakspace 23.1.8\null }, $Q\simeq(\walkingid^{n-d})^*U_d$ for some $U_d\in\Mol_d$ with $\Gen_d(U_d)\neq\varnothing$.
Choosing an active map $u_d\colon U_d\actto\mathsf b_d$ (\lk{lemma.23.1.13}{Lemma\nobreakspace 23.1.13\null }) yields $f_2=(\walkingid^{n-d})^*(u_d)\colon Q\actto(\walkingid^{n-d})^*\mathsf b_d$ in $\Mol_n$.
Because $i<d$, we have $\partial_i^-((\walkingid^{n-d})^*\mathsf b_d)\simeq\partial_i^-(\mathsf b_d)\simeq\tau_i\simeq\partial_i^+(\tau_n)$ (\lk{notation.23.1.1}{Notation\nobreakspace 23.1.1\null }, \lk{lemma.3.4.1}{Lemma\nobreakspace 3.4.1\null }\lk{section*.309}{\textup{{\textup  {(i)}}\null }}--\lk{section*.310}{\textup{{\textup  {(ii)}}\null }}).
Since $\tau_i$ is terminal in $\Mol_i$ (\lk{notation.23.1.1}{Notation\nobreakspace 23.1.1\null }), $(\phi_1,f_2)$ defines a morphism $(\xi_1,Q)\to(\eta(\tau_n),(\walkingid^{n-d})^*\mathsf b_d)$ in $\cD_i^{\SubSpan}$.
Applying $\operatorname{ext}_i^{\mathrm{post}}$ gives a morphism $\phi=\operatorname{ext}_i^{\mathrm{post}}(\phi_1,f_2)\colon\xi\to\xi'$ in $\SubSpan_n$ with $\ins(\xi')=\ins(\eta(\tau_n))\simeq\tau_n=c_0$ (\lk{section*.637}{Proposition\nobreakspace 7.1.10\null \nobreakspace\textup{{\textup  {(iv)}}\null }}).
By \lk{section*.642}{Lemma\nobreakspace 7.1.16\null \nobreakspace\textup{{\textup  {(i)}}\null }}, \lk{section*.637}{Proposition\nobreakspace 7.1.10\null \nobreakspace\textup{{\textup  {(iv)}}\null }}, and \lk{lemma.1.1.33}{Lemma\nobreakspace 1.1.33\null }, its target satisfies
\[
  \subst(\xi')\;\simeq\;(\walkingid^{n-d})^*\mathsf b_d\circ_i\subst\bigl(\eta(\tau_n)\bigr)
  \;\simeq\;(\walkingid^{n-d})^*\mathsf b_d\circ_i\tau_n
  \;\simeq\;(\walkingid^{n-d})^*\mathsf b_d.
\]

\emph{Step~4: the square, and the contradiction.}
By \lk{corollary.7.1.46}{Corollary\nobreakspace 7.1.46\null }, $\phi$ yields the commutative active--inert square in $\Mol_n^+$
\[
  \dg{196}{112.0469pt}{26.32329pt}{28.2662pt}
\]
Then $g\circ f=g\circ j\circ a$ factors through $c_0$.
However, $g$ is active and $\dimeff((\walkingid^{n-d})^*\mathsf b_d)=d\geq1$ (\lk{definition.3.3.1}{Definition\nobreakspace 3.3.1\null }, \lk{lemma.23.1.8}{Lemma\nobreakspace 23.1.8\null }), so $(\walkingid^{n-d})^*\mathsf b_d\not\simeq c_0$ and hence $g$ does not factor through $c_0$, a contradiction.

\emph{Assertion~\lk{section*.2620}{\textup{{\textup  {(iii)}}\null }}.}
Because $(\Act,\Inert)$ is an orthogonal factorization system on $\Mol_n^+$ (\lk{theorem.7.1.41}{Theorem\nobreakspace 7.1.41\null }), $\Inert=\Act^\perp$.
\end{proof}

\begin{corollary}[Every autoequivalence of $\Mol_n^+$ preserves and reflects inert arrows]
\label{cor:edict-autoequivalences-preserve-inert}
For every $n\geq0$, the inclusion of path components (\lk{notation.23.1.2}{Notation\nobreakspace 23.1.2\null })
\[
  \Aut^{\Inert}(\Mol_n^+)\xrightarrow{\;\simeq\;}\Aut(\Mol_n^+)
\]
is an equivalence of $\infty$-groups.
\end{corollary}
\begin{proof}[prf:edict-autoequivalences-preserve-inert]
Let $\Phi\in\Aut(\Mol_n^+)$.
By \lk{section*.2618}{Proposition\nobreakspace 23.1.16\null \nobreakspace\textup{{\textup  {(i)}}\null }}, $\Phi(c_0)\simeq c_0$.
Since the condition of \lk{section*.2619}{Proposition\nobreakspace 23.1.16\null \nobreakspace\textup{{\textup  {(ii)}}\null }} is stated in terms of composition and $c_0$, $\Phi$ preserves $\Act$.
By \lk{section*.2620}{Proposition\nobreakspace 23.1.16\null \nobreakspace\textup{{\textup  {(iii)}}\null }}, $\Phi$ preserves $\Inert=\Act^\perp$.
Applying the same argument to $\Phi^{-1}$ shows that $\Phi$ also reflects $\Inert$.
Hence $\Phi\in\Aut^{\Inert}(\Mol_n^+)$, so $\Aut^{\Inert}(\Mol_n^+)\xrightarrow{\simeq}\Aut(\Mol_n^+)$.
\end{proof}

\begin{remark}[The active criterion needs non-globular test objects]
\label{rem:edict-active-criterion-bubble}
The test objects $Z$ in \lk{section*.2619}{Proposition\nobreakspace 23.1.16\null \nobreakspace\textup{{\textup  {(ii)}}\null }} cannot be restricted to $\Theta_n$.
In $\Mol_2^+$, let $\iota\colon\walkingid^*c_1\inertto c_2$ be the inert inclusion of the source $1$-cell, which is not active.
For every $T\in\Theta_2$, morphisms $c_2\to T$ in $\Mol_2^+$ are functors in $\Catn{2}$ (\lk{section*.776}{Proposition\nobreakspace 7.3.15\null \nobreakspace\textup{{\textup  {(iii)}}\null }}).
Since $T$ has no non-identity $2$-cell with an identity source, every functor $c_2\to T$ whose source $1$-cell is an identity factors through $c_0$.
Hence $\iota$ passes the test against every $Z\in\Theta_2$.
The mark $g\colon c_2\actto\mathsf b_2$ of the walking scalar $2$-cell (\lk{example.3.6.3}{Example\nobreakspace 3.6.3\null }) does not pass it.
Let $M$ be the middle object of the active--inert factorization of $g\circ\iota$.
It has no $2$-generators, because it receives an active map from $\walkingid^*c_1$, and no $1$-generators, because it maps inertly to $\mathsf b_2$.
Hence $M\simeq c_0$ (\lk{lemma.23.1.8}{Lemma\nobreakspace 23.1.8\null }), and $g\circ\iota$ factors through $c_0$, whereas the active map $g$ does not.
\end{remark}

\begin{lemma}[Globular sums are closed under composition in $\Mol_n$]
\label{lem:edict-theta-composition-closed}
Let $0\leq i<n$, and let $P,Q\in\Theta_n$ (\lk{section*.776}{Proposition\nobreakspace 7.3.15\null \nobreakspace\textup{{\textup  {(iii)}}\null }}) satisfy $\partial_i^+P\simeq\partial_i^-Q$.
Then $Q\circ_i P\in\Theta_n$.
\end{lemma}

Had\v{z}ihasanovi\'{c} proves closure under pasting for strict thetas and characterizes them as the molecules whose principal ideals are globes \cite[{\S9.1}]{Had24}.
\begin{proof}[prf:edict-theta-composition-closed]
We induct on $n\geq1$.
\begin{enumerate}[label=\textup{(\alph*)}]
  \item If $i=0$, then the interface is $c_0$, and $Q\circ_0 P$ concatenates outer lists in $\Theta_n=\Delta\wr\Theta_{n-1}$ (\lk{proposition.A.3.15}{Proposition\nobreakspace A.3.15\null }, \lk{proposition.5.3.13}{Proposition\nobreakspace 5.3.13\null }).
  \item If $1\leq i<n$, write $P\simeq[m](P_1,\ldots,P_m)$ and $Q\simeq[m'](Q_1,\ldots,Q_{m'})$ with $P_r,Q_s\in\Theta_{n-1}$ (\lk{proposition.A.3.15}{Proposition\nobreakspace A.3.15\null }).
  Then $P\simeq\Sigma P_m\circ_0\cdots\circ_0\Sigma P_1$ for $m\geq1$ and $P\simeq c_0$ for $m=0$, and $Q$ has the same description (\lk{section*.483}{Lemma\nobreakspace 5.3.8\null \nobreakspace\textup{{\textup  {(i)}}\null }}).
  Suspension shifts faces (\lk{proposition.4.1.11}{Proposition\nobreakspace 4.1.11\null }), so the equivalence
  \[
    [m](\partial_{i-1}^+P_1,\ldots,\partial_{i-1}^+P_m)\simeq\partial_i^+P\simeq\partial_i^-Q\simeq[m'](\partial_{i-1}^-Q_1,\ldots,\partial_{i-1}^-Q_{m'})
  \]
  in $\Theta_i=\Delta\wr\Theta_{i-1}$ (\lk{section*.311}{Lemma\nobreakspace 3.4.1\null \nobreakspace\textup{{\textup  {(iii)}}\null }}, \lk{proposition.A.3.16}{Proposition\nobreakspace A.3.16\null }, \lk{proposition.A.3.15}{Proposition\nobreakspace A.3.15\null }) forces $m=m'$ and $\partial_{i-1}^+P_r\simeq\partial_{i-1}^-Q_r$ for each $1\leq r\leq m$.
  Interchange with $\circ_0$ (\lk{lemma.23.1.9}{Lemma\nobreakspace 23.1.9\null }), \lk{proposition.4.1.11}{Proposition\nobreakspace 4.1.11\null }, and the induction hypothesis give
  \[
    Q\circ_i P\;\simeq\;[m](Q_1\circ_{i-1}P_1,\ldots,Q_m\circ_{i-1}P_m)\in\Theta_n.
    \qedhere
  \]
\end{enumerate}
\end{proof}

\begin{proposition}[Globes, atoms, and globular sums are intrinsic to $\Mol_n^+$]
\label{prop:edict-intrinsic-globes-atoms-theta}
Let $n\geq0$.
\begin{enumerate}[label=\textup{(\roman*)}]
  \item\ilb{item:edict-intrinsic-globes}
    $c_n$ is the unique initial object of $\Mol_n=(\Mol_n^+)^{\Act}$, and $((\Mol_n^+)^{\Inert})_{/c_n}$ is equivalent to the finite globular face poset $\Face_n^{\triangleright}$ (\lk{notation.1.1.26}{Notation\nobreakspace 1.1.26\null }) of height~$n$ whose height-$k$ vertices ($0\leq k\leq n$) all have underlying object $c_k$.
  \item\ilb{item:edict-intrinsic-dimension}
    For every $Y\in\Mol_n^+$,
    \[
      \dimeff(Y)=\min\bigl\{k\in\{0,\ldots,n\}:\Map_{\Mol_n}(c_k,Y)\neq\varnothing\bigr\}.
    \]
  \item\ilb{item:edict-intrinsic-atoms}
    For $0\leq k\leq n$ and $Y\in\Mol_n^+$ with $\dimeff(Y)=k$, $Y$ belongs to $\Atom_n\hookrightarrow(\Mol_n^+)^{\Inert}$ (\lk{definition.7.2.39}{Definition\nobreakspace 7.2.39\null }) if and only if every non-equivalence inert arrow $j\colon X\inertto Y$ satisfies $\dimeff(X)<k$.
  \item\ilb{item:edict-intrinsic-theta}
    An object $Y\in\Mol_n^+$ belongs to $\Theta_n\hookrightarrow\Mol_n^+$ (\lk{section*.776}{Proposition\nobreakspace 7.3.15\null \nobreakspace\textup{{\textup  {(iii)}}\null }}) if and only if every inert arrow $A\inertto Y$ with $A\in\Atom_n$ satisfies $A\in\{c_0,\ldots,c_n\}$.
\end{enumerate}
\end{proposition}
\begin{proof}[prf:edict-intrinsic-globes-atoms-theta]
\emph{Assertion~\lk{section*.2624}{\textup{{\textup  {(i)}}\null }}.}
For $n=0$, both categories are trivial and $\Face_0=\varnothing$ (\lk{convention.7.1.47}{Convention\nobreakspace 7.1.47\null }); assume $n\geq1$.
The identity of $c_n$ is initial in $\Mol_n\hookrightarrow(\Free_n)_{c_n/}$ (\lk{definition.3.1.1}{Definition\nobreakspace 3.1.1\null }), and $\Mol_n=(\Mol_n^+)^{\Act}$ (\lk{theorem.7.1.41}{Theorem\nobreakspace 7.1.41\null }).

We first show that $((\Mol_n^+)^{\Inert})_{/c_n}\simeq(\Theta_n^{\Inert})_{/c_n}$.
Let $j\colon X\inertto c_n$ be inert, and let $p_X\colon c_n\actto X$ be the mark of $X$.
Then $(X,p_X)$ is the marked support of the cell $\rho_n(j)\circ p_X\colon c_n\to c_n$, so $X$ is globular (\lk{definition.1.3.1}{Definition\nobreakspace 1.3.1\null }, \lk{lemma.5.3.15}{Lemma\nobreakspace 5.3.15\null }), and \lk{section*.776}{Proposition\nobreakspace 7.3.15\null \nobreakspace\textup{{\textup  {(iii)}}\null }} gives the claim.

The only inert map into $c_0$ is $\id_{c_0}$.
By \lk{section*.487}{Definition\nobreakspace 5.3.9\null \nobreakspace\textup{{\textup  {(2)}}\null }}, an inert map into $c_k=[1](c_{k-1})$ with $1\leq k\leq n$ is one of the two vertices $\sigma_0^\pm\colon c_0\to c_k$ or the suspension of an inert map into $c_{k-1}$.
Since $\Sigma\sigma_a^\epsilon=\sigma_{a+1}^\epsilon$ (\lk{lemma.4.1.5}{Lemma\nobreakspace 4.1.5\null }), induction on $k$ shows that the inert maps into $c_k$ are $\id_{c_k}$ and the faces $\sigma_a^\pm\colon c_a\to c_k$ for $0\leq a<k$.
For $a<b<n$, the identity $\sigma_b^\delta\circ\sigma_a^\epsilon=\sigma_a^\epsilon$ (\lk{section*.63}{Proposition\nobreakspace 1.1.28\null \nobreakspace\textup{{\textup  {(iii)}}\null }\nobreakspace\textup{{\textup  {(a)}}\null }}) shows that the slice has exactly one arrow from $\sigma_a^\epsilon$ to $\sigma_b^\delta$.
Between two faces of the same dimension there are only identities.
Thus the slice is the poset $\Face_n^{\triangleright}=\Face_n\cup\{(n,\ast)\}$ (\lk{notation.1.1.26}{Notation\nobreakspace 1.1.26\null }), whose height-$k$ vertices have underlying object $c_k$.

\emph{Assertion~\lk{section*.2625}{\textup{{\textup  {(ii)}}\null }}.}
By \lk{lemma.23.1.8}{Lemma\nobreakspace 23.1.8\null }, $\Map_{\Mol_n}(c_k,Y)\neq\varnothing$ if and only if $\dimeff(Y)\leq k$.

\emph{Assertion~\lk{section*.2626}{\textup{{\textup  {(iii)}}\null }}.}
For $k=0$, $Y\simeq c_0$ is an atom (\lk{lemma.23.1.8}{Lemma\nobreakspace 23.1.8\null }, \lk{convention.7.2.37}{Convention\nobreakspace 7.2.37\null }), and every inert arrow into $c_0$ is an equivalence because $\Occ(c_0)\simeq\ast$.
Assume $1\leq k\leq n$.
Suppose first that $Y\simeq(\walkingid^{n-k})^*A$ lies in $\Atom_n$ for a $k$-atom $(A,a_A)\in\Mol_k$, and let $j\colon X\inertto Y$ be a non-equivalence inert arrow.
Since $\rho_n(j)$ is inert, it maps $\Gen_r(X)$ to $\Gen_r(Y)$ for every $r$ (\lk{construction.7.1.44}{Construction\nobreakspace 7.1.44\null }, \lk{theorem.2.6.2}{Theorem\nobreakspace 2.6.2\null }), so $\dimeff(X)\leq k$.
Suppose for contradiction that $\dimeff(X)=k$.
Pick $e\in\Gen_k(X)$ with supporting $k$-atom $(A_e,a_e)$ (\lk{proposition.3.3.4}{Proposition\nobreakspace 3.3.4\null }, \lk{notation.3.3.5}{Notation\nobreakspace 3.3.5\null }), and let $u\colon(\walkingid^{n-k})^*A_e\inertto X$ be the corresponding inert arrow (\lk{section*.736}{Proposition\nobreakspace 7.2.38\null \nobreakspace\textup{{\textup  {(i)}}\null }}).
The inert functor $h=\rho_n(j\circ u)\colon A_e\inertto A$ preserves generators (\lk{theorem.2.6.2}{Theorem\nobreakspace 2.6.2\null }), so it carries the $k$-generator $a_e$ of $A_e$ to the unique $k$-generator $a_A$ of $A$.
Hence it carries the mark of $(\walkingid^{n-k})^*A_e$ to the mark of $Y$ (\lk{section*.278}{Theorem\nobreakspace 3.2.3\null \nobreakspace\textup{{\textup  {(iv)}}\null }}):
\[
  h\circ a_e\circ\walkingid^{n-k}\;\simeq\;a_A\circ\walkingid^{n-k}\colon c_n\longrightarrow A.
\]
Both marks are active and $h$ is inert, so $h$ is an equivalence by uniqueness of active--inert factorizations (\lk{section*.88}{Proposition\nobreakspace 1.2.15\null \nobreakspace\textup{{\textup  {(vi)}}\null }}).
By \lk{section*.2615}{Corollary\nobreakspace 23.1.15\null \nobreakspace\textup{{\textup  {(ii)}}\null }}, $j\circ u$ is an equivalence, and by \lk{section*.2616}{Corollary\nobreakspace 23.1.15\null \nobreakspace\textup{{\textup  {(iii)}}\null }}, so is $j$, a contradiction.
Hence $\dimeff(X)<k$.
Conversely, if $\dimeff(Y)=k\geq1$ and $Y\notin\Atom_n$, then every $e\in\Gen_k(Y)$ yields a non-equivalence inert arrow $(\walkingid^{n-k})^*A_e\inertto Y$ whose source has effective dimension~$k$ (\lk{section*.736}{Proposition\nobreakspace 7.2.38\null \nobreakspace\textup{{\textup  {(i)}}\null }}).

\emph{Assertion~\lk{section*.2627}{\textup{{\textup  {(iv)}}\null }}.}
If $Y\in\Theta_n$, then by \lk{corollary.7.2.40}{Corollary\nobreakspace 7.2.40\null } and \lk{lemma.20.7.4}{Lemma\nobreakspace 20.7.4\null }, every inert arrow $A\inertto Y$ with $A\in\Atom_n$ has $A\in\{c_0,\ldots,c_n\}$.
Conversely, suppose that every inert arrow $A\inertto Y$ with $A\in\Atom_n$ has $A\in\{c_0,\ldots,c_n\}$.
Then every $k$-generator of $Y$ has supporting $k$-atom $c_k$, for every $1\leq k\leq n$ (\lk{section*.736}{Proposition\nobreakspace 7.2.38\null \nobreakspace\textup{{\textup  {(i)}}\null }}, \lk{section*.278}{Theorem\nobreakspace 3.2.3\null \nobreakspace\textup{{\textup  {(iv)}}\null }}).
We show by induction on $n\geq0$ and on the generation of $Y\in\Mol_n$ (\lk{theorem.3.3.7}{Theorem\nobreakspace 3.3.7\null }) that every $Y$ with this property lies in $\Theta_n$:
\begin{enumerate}[label=\textup{(\alph*)}]
  \item the case $n=0$ is trivial;
  \item if $Y=\walkingid^*B$, then the generators of $B$ have the same supports in $B$ and in $Y$, so $B\in\Theta_{n-1}$ by induction on $n$, and $Y\in\Theta_n$ by uniqueness of active marks (\lk{proposition.5.3.13}{Proposition\nobreakspace 5.3.13\null });
  \item if $Y$ is an $n$-atom, then $Y$ is the support of its unique $n$-generator, so $Y\simeq c_n$;
  \item if $Y=Q\circ_i P$, then the inert legs $P,Q\inertto Y$ preserve supports (\lk{section*.102}{Lemma\nobreakspace 1.3.5\null \nobreakspace\textup{{\textup  {(ii)}}\null }}), so $P,Q\in\Theta_n$ by the induction hypothesis, and $Y\in\Theta_n$ by \lk{lemma.23.1.19}{Lemma\nobreakspace 23.1.19\null }.\qedhere
\end{enumerate}
\end{proof}

\begin{proposition}[Autoequivalences fix globes, atoms, and $\Theta_n$]
\label{prop:edict-globes-atoms-theta}
Let $n\geq0$ and let $\Phi\in\Aut(\Mol_n^+)$ (\lk{notation.23.1.2}{Notation\nobreakspace 23.1.2\null }).
Then $\Phi(c_k)\simeq c_k$ for all $0\leq k\leq n$, $\dimeff(\Phi(Y))=\dimeff(Y)$ for every $Y\in\Mol_n^+$, and $\Phi$ carries $\Atom_n$ and $\Theta_n$ onto themselves.
Consequently, the inclusions of path components
\[
  \Aut^{\Inert}_\Theta(\Mol_n^+)\xrightarrow{\;\simeq\;}\Aut^{\Inert}(\Mol_n^+)\xrightarrow{\;\simeq\;}\Aut(\Mol_n^+)
\]
are equivalences of $\infty$-groups.
\end{proposition}
\begin{proof}[prf:edict-globes-atoms-theta]
By \lk{corollary.23.1.17}{Corollary\nobreakspace 23.1.17\null }, $\Phi$ and $\Phi^{-1}$ preserve $\Act$ and $\Inert$.
By \lk{proposition.23.1.20}{Proposition\nobreakspace 23.1.20\null }\lk{section*.2624}{\textup{{\textup  {(i)}}\null }}, $\Phi$ fixes the initial object $c_n$ of $\Mol_n$ and induces an autoequivalence of $((\Mol_n^+)^{\Inert})_{/c_n}\simeq\Face_n^{\triangleright}$, preserving height and hence fixing $c_k$ for every $0\leq k\leq n$.
By~\lk{section*.2625}{\textup{{\textup  {(ii)}}\null }}, $\dimeff(\Phi(Y))=\dimeff(Y)$ for every $Y\in\Mol_n^+$.
By~\lk{section*.2626}{\textup{{\textup  {(iii)}}\null }} and~\lk{section*.2627}{\textup{{\textup  {(iv)}}\null }}, applied to both $\Phi$ and $\Phi^{-1}$, $\Phi$ carries $\Atom_n$ and $\Theta_n$ onto themselves.
Thus $\Phi\in\Aut^{\Inert}_\Theta(\Mol_n^+)$, giving the displayed equivalences.
\end{proof}

\begin{lemma}[Extensions of the identity of $\Mol_n$ form its centre]
\label{lem:edict-occurrence-rigidity}
For every $n\geq0$, the connecting map of the fibre sequence of $\operatorname{res}_{\Act}\colon\Aut^{\Inert}(\Mol_n^+)\to\Aut(\Mol_n)$ (\lk{notation.23.1.2}{Notation\nobreakspace 23.1.2\null }) induces an equivalence
\[
  Z(\Mol_n)\;\simeq\;\Omega_{\id_{\Mol_n}}\Aut(\Mol_n)
  \xrightarrow{\;\simeq\;}
  \fib_{\id_{\Mol_n}}(\operatorname{res}_{\Act}).
\]
\end{lemma}
\begin{proof}[prf:edict-occurrence-rigidity]
Every point $(\alpha,\gamma)\in\fib_{\id_{\Mol_n}}(\operatorname{res}_{\Act})$ fixes every object up to equivalence, hence carries $\Theta_n\hookrightarrow\Mol_n^+$ and $\Theta_n^{\Act}\hookrightarrow\Mol_n$ onto themselves.
Writing $\Aut_\Theta(\Mol_n)\subseteq\Aut(\Mol_n)$ for the union of components carrying $\Theta_n^{\Act}$ onto itself, we have $\fib_{\id_{\Mol_n}}(\operatorname{res}_{\Act})\simeq\fib_{\id_{\Mol_n}}(f)$ for the restriction $f\colon\Aut^{\Inert}_\Theta(\Mol_n^+)\to\Aut_\Theta(\Mol_n)$.
Composing with $g\colon\Aut_\Theta(\Mol_n)\to\Aut(\Theta_n^{\Act})$ yields a fibre sequence $\fib_{\id}(f)\to\fib_{\id}(g\circ f)\to\fib_{\id}(g)$.
By \lk{theorem.23.1.6}{Theorem\nobreakspace 23.1.6\null } and \lk{lemma.23.1.4}{Lemma\nobreakspace 23.1.4\null }, $g\circ f$ is an injection of discrete $\infty$-groups, so $\fib_{\id}(g\circ f)\simeq\ast$ and $\Omega_{\id}\Aut(\Theta_n^{\Act})\simeq\ast$.
Hence the connecting maps give equivalences
\[
  Z(\Mol_n)
  \;\simeq\;\Omega_{\id}\Aut(\Mol_n)
  \;\simeq\;\Omega_{\id}\Aut_\Theta(\Mol_n)
  \;\xleftarrow{\;\simeq\;}\;\Omega_{\id}\bigl(\fib_{\id}(g)\bigr)
  \;\xrightarrow{\;\simeq\;}\;\fib_{\id}(f)
  \;\simeq\;\fib_{\id_{\Mol_n}}(\operatorname{res}_{\Act}),
\]
whose composite is the connecting map of $\operatorname{res}_{\Act}$.
\end{proof}

\section[Higher-homotopy rigidity, uniqueness, and duality]{Higher-homotopy rigidity, escape uniqueness, and duality}\label{sec:edict-higher-rigidity}

For every inert arrow $j$ of $\Theta_n$, the restriction $j^!$ of $\Mol(-)$ has a fully faithful left adjoint $j_!$ and is therefore a localization (\lk{lemma.23.2.6}{Lemma\nobreakspace 23.2.6\null }).
The active retraction of $j$ (\lk{construction.23.2.1}{Construction\nobreakspace 23.2.1\null }, \lk{lemma.23.2.2}{Lemma\nobreakspace 23.2.2\null }) gives a section of $j^!$, and precomposition with this section inverts $(j^!)^*$ on the functors that factor through $j^!$.
Hence natural automorphisms of $\Mol(-)$ on $\Theta_n^{\op}$ are determined by their restrictions to active arrows (\lk{lemma.23.2.7}{Lemma\nobreakspace 23.2.7\null }).
This gives $Z(\Mol_n)\simeq\ast$ (\lk{theorem.23.2.10}{Theorem\nobreakspace 23.2.10\null }) and an identity criterion for autoequivalences of $\Mol_n$ (\lk{proposition.23.2.11}{Proposition\nobreakspace 23.2.11\null }).
Consequently, the Escape Moduli equivalence is the unique extension of the Compact Moduli equivalence (\lk{corollary.23.2.12}{Corollary\nobreakspace 23.2.12\null }).
Cell reversal agrees with coordinate reflection on $\PastR[+]{n}$ (\lk{theorem.23.2.15}{Theorem\nobreakspace 23.2.15\null }).

\begin{construction}[Active retractions in $\Theta_n$]
\label{con:edict-active-retraction}
Using Berger's wreath recursion $\Theta_0=\{\bullet\}$, $\Theta_1=\Delta$, and $\Theta_n=\Delta\wr\Theta_{n-1}$ (\lk{proposition.A.3.15}{Proposition\nobreakspace A.3.15\null }) together with the active and inert classes of \lk{definition.5.3.9}{Definition\nobreakspace 5.3.9\null }, define for every $n\geq0$ and every inert morphism $j\colon T'\inertto T$ in $\Theta_n$ a morphism $\operatorname{Retr}_n(j)\colon T\to T'$ recursively as follows:
\begin{enumerate}[label=\textup{(\arabic*)}]
  \item for $n=0$, set $\operatorname{Retr}_0(\id_{c_0})=\id_{c_0}$;
  \item for $n=1$ and an inert morphism $j\colon[k]\inertto[m]$ given by $x\mapsto u+x$, set
  \[
    \operatorname{Retr}_1(j)(z)=\min\bigl(k,\max(0,z-u)\bigr)
    \qquad(0\leq z\leq m);
  \]
  \item for $n\geq2$, $T'=[k](S'_1,\ldots,S'_k)$, and $T=[m](S_1,\ldots,S_m)$: if $k=0$ (so $T'=c_0$), set $\operatorname{Retr}_n(j)\colon T\to c_0$ to be the unique morphism to $c_0$; if $k\geq1$, write $j=(j_0;\{j_r\}_{r=1}^k)$ with $j_0\colon[k]\inertto[m]$ ($r\mapsto u+r$) and $j_r\colon S'_r\inertto S_{u+r}$, and define $\operatorname{Retr}_n(j)\colon T\to T'$ to have outer map $\operatorname{Retr}_1(j_0)$ and inner maps $\operatorname{Retr}_{n-1}(j_r)\colon S_{u+r}\to S'_r$ for $u<q=u+r\leq u+k$.
\end{enumerate}
\end{construction}

\begin{lemma}[Active retractions on $\Theta_n$]
\label{lem:edict-active-retraction}
For every $n\geq0$, the assignment $j\mapsto\operatorname{Retr}_n(j)$ of \lk{construction.23.2.1}{Construction\nobreakspace 23.2.1\null } defines a strict functor $\operatorname{Retr}_n\colon(\Theta_n^{\Inert})^{\op}\to\Theta_n^{\Act}$ that is the identity on objects and satisfies:
\begin{enumerate}[label=\textup{(\roman*)}]
  \item\ilb{item:edict-active-retraction-inert-map}
    $\operatorname{Retr}_n(j)\circ j=\id_{T'}$ for every inert morphism $j\colon T'\inertto T$ in $\Theta_n$;
  \item\ilb{item:edict-active-retraction-compatibility-retractions-inert-squares}
    for every commutative square in $\Theta_n$ on the left below with $a,a'\in\Theta_n^{\Act}$ and $j_1,j_0\in\Theta_n^{\Inert}$, the square on the right commutes in $\Theta_n^{\Act}$:
    \[
      \dg{197}{85.91087pt}{31.51997pt}{30.10838pt}
      \qquad\Longrightarrow\qquad
      \dg{198}{147.96027pt}{29.74336pt}{31.68138pt}
    \]
  \item\ilb{item:edict-active-retraction-unique-extension-along-inert-map}
    for every inert morphism $j\colon T'\inertto T$ and every active morphism $a'\colon T'\actto B$ in $\Theta_n$, there is a unique morphism $a\colon T\to B$ in $\Theta_n$ with $a\circ j=a'$, namely the active morphism $a=a'\circ\operatorname{Retr}_n(j)$.
\end{enumerate}
\end{lemma}
\begin{proof}[prf:edict-active-retraction]
\emph{Step~1: active morphisms in $\Delta\wr\Theta_{n-1}$.}
By \lk{definition.5.3.9}{Definition\nobreakspace 5.3.9\null }, \lk{proposition.5.3.13}{Proposition\nobreakspace 5.3.13\null }, and \lk{lemma.5.3.15}{Lemma\nobreakspace 5.3.15\null }, a morphism $f=(f_0;\{f_{q,s}\})\colon[m](S_1,\ldots,S_m)\to[N](R_1,\ldots,R_N)$ in $\Theta_n$ ($n\geq2$) is active if and only if $f_0\colon[m]\to[N]$ is active in $\Delta$ and every $f_{q,s}\colon S_q\to R_s$ ($f_0(q-1)<s\leq f_0(q)$) is active in $\Theta_{n-1}$.

\emph{Step~2: the cases $n=0$ and $n=1$.}
For $n=0$, $\Theta_0=\{c_0\}$ is trivial.
For $n=1$ ($\Theta_1=\Delta$), let $j\colon[k]\inertto[m]$ be $x\mapsto u+x$.
Then $\operatorname{Retr}_1(j)(0)=0$ and $\operatorname{Retr}_1(j)(m)=k$, so $\operatorname{Retr}_1(j)$ is active, $\operatorname{Retr}_1(j)\circ j=\id_{[k]}$, and for composable inert maps $j_1,j_2$ we have $\operatorname{Retr}_1(j_2\circ j_1)=\operatorname{Retr}_1(j_1)\circ\operatorname{Retr}_1(j_2)$.
For~\lk{section*.2632}{\textup{{\textup  {(ii)}}\null }}, if $a\colon[m]\actto[N]$ is active and $a\circ j_1=j_0\circ a'$, then $j_0$ embeds $[a(u),a(u+k)]$ and $a'(x)=a(u+x)-a(u)$, so checking $z\leq u$, $u\leq z\leq u+k$, and $z\geq u+k$ gives $a'\circ\operatorname{Retr}_1(j_1)=\operatorname{Retr}_1(j_0)\circ a$.
For~\lk{section*.2633}{\textup{{\textup  {(iii)}}\null }}, if $v\colon[m]\to[N]$ has $v\circ j$ active, then $v(u)=0$ and $v(u+k)=N$ force $v(z)=0$ for $z\leq u$ and $v(z)=N$ for $z\geq u+k$, so $v=(v\circ j)\circ\operatorname{Retr}_1(j)$ uniquely.

\emph{Step~3: the case $n\geq2$.}
Assume the lemma holds in dimension $n-1$, and let $j\colon T'\inertto T$ with $T'=[k](S'_1,\ldots,S'_k)$ and $T=[m](S_1,\ldots,S_m)$.
If $k=0$ ($T'=c_0$), then $\operatorname{Retr}_n(j)\colon T\actto c_0$ is the unique morphism to the terminal object $c_0$, and all assertions hold; assume $k\geq1$, with outer map $j_0(r)=u+r$ and inner maps $j_r\colon S'_r\inertto S_{u+r}$.
By Step~1, Step~2, and the induction hypothesis, $\operatorname{Retr}_n(j)$ is active.
\begin{enumerate}[label=\textup{(\alph*)}]
  \item \emph{Functoriality and~\lk{section*.2631}{\textup{{\textup  {(i)}}\null }}.}
  Let $j_1\colon T''\inertto T'$ and $j_2\colon T'\inertto T$ be composable inert maps, and let $\ell$ be the outer length of $T''$.
  The outer map of $\operatorname{Retr}_n(j_2\circ j_1)$ is $\operatorname{Retr}_1(j_{2,0}\circ j_{1,0})=\operatorname{Retr}_1(j_{1,0})\circ\operatorname{Retr}_1(j_{2,0})$ by Step~2.
  Its inner maps are those at the indices $q=j_{2,0}(r')$ with $r'=j_{1,0}(r)$ and $1\leq r\leq\ell$, and by induction
  \[
    \operatorname{Retr}_{n-1}(j_{2,r'}\circ j_{1,r})=\operatorname{Retr}_{n-1}(j_{1,r})\circ\operatorname{Retr}_{n-1}(j_{2,r'}).
  \]
  Thus $\operatorname{Retr}_n(j_2\circ j_1)=\operatorname{Retr}_n(j_1)\circ\operatorname{Retr}_n(j_2)$.
  Moreover, $\operatorname{Retr}_n(j)\circ j=\id_{T'}$ holds on the outer map by Step~2 and on each inner map $j_r$ ($1\leq r\leq k$) by induction.
  \item \emph{Assertion~\lk{section*.2632}{\textup{{\textup  {(ii)}}\null }}.}
  Given $a\circ j_1=j_0\circ a'$ with $a\colon T_1\actto T_0=[N](R_1,\ldots,R_N)$, write the outer inert map of $j_1$ as $r\mapsto u+r$ and the outer inert map of $j_0$ as $s'\mapsto u_0+s'$.
  If $a_0(u)=a_0(u+k)$, then both sides map to $c_0$ and agree.
  Otherwise, Step~2 gives $\operatorname{Retr}_1(j_{0,0})\circ a_0=a'_0\circ\operatorname{Retr}_1(j_{1,0})$, and for every pair $(q,s)=(u+r,u_0+s')$ with $1\leq r\leq k$ and $a'_0(r-1)<s'\leq a'_0(r)$, the induction hypothesis applied to $a_{u+r,u_0+s'}\circ j_{1,r}=j_{0,s'}\circ a'_{r,s'}$ gives $\operatorname{Retr}_{n-1}(j_{0,s'})\circ a_{u+r,u_0+s'}=a'_{r,s'}\circ\operatorname{Retr}_{n-1}(j_{1,r})$.
  \item \emph{Assertion~\lk{section*.2633}{\textup{{\textup  {(iii)}}\null }}.}
  Suppose $v\colon T\to B=[N](R_1,\ldots,R_N)$ has $v\circ j$ active.
  If $N=0$, then $B=c_0$ is terminal, so $v=(v\circ j)\circ\operatorname{Retr}_n(j)$ is the unique map $T\to c_0$.
  If $k,N\geq1$, then $v_0\circ j_0$ is active in $\Delta$, so Step~2 gives $v_0=(v_0\circ j_0)\circ\operatorname{Retr}_1(j_0)$ uniquely.
  For every $u<q=u+r\leq u+k$ and $v_0(q-1)<s\leq v_0(q)$, the composite $v_{u+r,s}\circ j_r=(v\circ j)_{r,s}$ is active, so the induction hypothesis gives $v_{u+r,s}=(v\circ j)_{r,s}\circ\operatorname{Retr}_{n-1}(j_r)$ uniquely.
  Hence $v=(v\circ j)\circ\operatorname{Retr}_n(j)$ uniquely.\qedhere
\end{enumerate}
\end{proof}

\begin{lemma}[Right cancellation of active maps in $\Theta_n$]
\label{lem:edict-theta-active-right-cancellation}
Let $n\geq0$, and let $g,h$ be composable morphisms in $\Theta_n$.
If $h\circ g$ is active, then $h$ is active.
\end{lemma}
\begin{proof}[prf:edict-theta-active-right-cancellation]
For $n=0$, every morphism in $\Theta_0=\{c_0\}$ is the identity.
For $n\geq1$, write $g=j_g\circ a_g$, $h=j_h\circ a_h$, and $a_h\circ j_g=j'\circ a'$ for the unique active--inert factorizations in $\Theta_n$ (\lk{lemma.5.3.11}{Lemma\nobreakspace 5.3.11\null }).
Then $h\circ g=(j_h\circ j')\circ(a'\circ a_g)$ is the active--inert factorization of the active morphism $h\circ g$, so $j_h\circ j'$ is an equivalence.
Since $j_h\circ j'$ is an equivalence, $j_h$ is a split epimorphism.
It is a split monomorphism by \lk{lemma.23.2.2}{Lemma\nobreakspace 23.2.2\null }.
Hence $j_h$ is invertible and $h=j_h\circ a_h$ is active.
\end{proof}

\begin{notation}[Molecules over globular sums]
\label{not:edict-molecules-over-theta}
Let $n\geq0$.
Write $\Mol(-)\colon\Theta_n^{\op}\to\CatInf$ for the functor sending $T\mapsto\Mol(T)$ and an arrow $g$ to the restriction $g^!$, and write $\Mol(-)|_{\Act}\colon(\Theta_n^{\Act})^{\op}\to\CatInf$ for its restriction along the wide inclusion $(\Theta_n^{\Act})^{\op}\to\Theta_n^{\op}$.
For an inert arrow $j\colon T'\inertto T$ in $\Theta_n$, write $\operatorname{Inv}(j^!)$ for the class of arrows of $\Mol(T)$ inverted by the restriction $j^!\colon\Mol(T)\to\Mol(T')$.
For an $\infty$-category $\cX$, write $\Fun^{\mathrm{loc}_j}(\Mol(T),\cX)\subseteq\Fun(\Mol(T),\cX)$ for the full subcategory of functors inverting $\operatorname{Inv}(j^!)$, and $\Map^{\mathrm{loc}_j}(\Mol(T),\cX)=\Fun^{\mathrm{loc}_j}(\Mol(T),\cX)^{\simeq}$.
\end{notation}

\begin{lemma}[Molecules over $D$ are molecules under $T$]
\label{lem:edict-molecules-undercategory}
Let $n\geq0$, and let $T=(D,t)\in\Mol_n$.
Then the functor $\Mol(D)\to(\Mol_n)_{T/}$ induced by active precomposition $t^!\colon\Mol(D)\to\Mol_n$ (\lk{lemma.3.2.2}{Lemma\nobreakspace 3.2.2\null }) is an equivalence, natural in $T\in(\Theta_n^{\Act})^{\op}$ (\lk{section*.776}{Proposition\nobreakspace 7.3.15\null \nobreakspace\textup{{\textup  {(iii)}}\null }}).
\end{lemma}
\begin{proof}[prf:edict-molecules-undercategory]
Let $\cC$ be the wide subcategory of $\Free_n$ on the active functors.
If $a$ and $f\circ a$ are active, then so is $f$ (\lk{section*.86}{Proposition\nobreakspace 1.2.15\null \nobreakspace\textup{{\textup  {(iv)}}\null }}), so $\Mol_n\simeq\cC_{c_n/}$ and $\Mol(D)\simeq\cC_{D/}$ (\lk{definition.3.1.1}{Definition\nobreakspace 3.1.1\null }).
For the same reason, the fibration of \lk{lemma.3.1.3}{Lemma\nobreakspace 3.1.3\null } restricts over $\cC$ to source evaluation $\Fun([1],\cC)\to\cC$, so restriction along active functors is the functoriality of $D\mapsto\cC_{D/}$.
Target evaluation $\cC_{c_n/}\to\cC$ therefore induces functors
\[
  (\Mol_n)_{T/}\longrightarrow\cC_{D/}\simeq\Mol(D),
\]
natural in $T=(D,t)\in\Mol_n^{\op}$.
They are equivalences by \lk{lemma.3.2.1}{Lemma\nobreakspace 3.2.1\null }, and their inverses send $a\colon D\actto E$ to the arrow $a\colon(D,t)\to(E,a\circ t)$, as $t^!$ does.
\end{proof}

\needspace{7\baselineskip}
\begin{lemma}[Inert restriction is a localization with fully faithful left adjoint]
\label{lem:edict-inert-left-adjoint}
Let $n\geq0$, and let $j\colon T'\inertto T$ be an inert arrow in $\Theta_n$ (\lk{notation.23.2.4}{Notation\nobreakspace 23.2.4\null }).
Then $j^!\colon\Mol(T)\to\Mol(T')$ admits a fully faithful left adjoint $j_!\colon\Mol(T')\hookrightarrow\Mol(T)$ with invertible unit $\id_{\Mol(T')}\xrightarrow{\simeq}j^!\circ j_!$.
For every $\infty$-category $\cX$, precomposition $(j^!)^*\colon\Fun(\Mol(T'),\cX)\hookrightarrow\Fun(\Mol(T),\cX)$ is fully faithful onto $\Fun^{\mathrm{loc}_j}(\Mol(T),\cX)$, and precomposition with $\operatorname{Retr}_n(j)^!\colon\Mol(T')\to\Mol(T)$ (\lk{construction.23.2.1}{Construction\nobreakspace 23.2.1\null }) induces an equivalence
\[
  (\operatorname{Retr}_n(j)^!)^*\colon\Map^{\mathrm{loc}_j}\bigl(\Mol(T),\cX\bigr)\xrightarrow{\;\simeq\;}\Map\bigl(\Mol(T'),\cX\bigr)
\]
with inverse $(j^!)^*$.
\end{lemma}
\begin{proof}[prf:edict-inert-left-adjoint]
Every inert arrow $j\colon T'\inertto T$ in $\Theta_n$ realizes a computad map $\Gen(T')\to\Gen(T)$ between computads with discrete generators (\lk{lemma.5.3.14}{Lemma\nobreakspace 5.3.14\null }, \lk{lemma.20.7.4}{Lemma\nobreakspace 20.7.4\null }).
We show by induction on $n$ that $\Gen_k(j)$ is injective for every $k$; the case $n=0$ is trivial.
Let $n\geq1$, and let $j$ have outer map $r\mapsto u+r$ and inner maps $j_r\colon S'_r\inertto S_{u+r}$ (\lk{definition.5.3.9}{Definition\nobreakspace 5.3.9\null }).
The outer map is injective on vertices, and for $k\geq1$ the summand $\Gen_{k-1}(S'_r)$ of $\Gen_k(T')$ maps by the injection $\Gen_{k-1}(j_r)$ to the summand $\Gen_{k-1}(S_{u+r})$ of $\Gen_k(T)$.
Given $(E',a')\in\Mol(T')$, \lk{proposition.2.8.4}{Proposition\nobreakspace 2.8.4\null } gives $T\amalg_{T'}E'\in\Free_n$ with $j'\colon E'\inertto T\amalg_{T'}E'$ inert and $a\colon T\actto T\amalg_{T'}E'$ active.
Set $j_!(E',a')=(T\amalg_{T'}E',a)\in\Mol(T)$.
Let $(E,b)\in\Mol(T)$, and let $b\circ j\simeq m\circ s$ with $s\colon T'\actto S$ active and $m\colon S\inertto E$ inert be its $(\Act,\Inert)$-factorization.
By the universal property of the pushout and active--inert orthogonality (\lk{proposition.1.2.15}{Proposition\nobreakspace 1.2.15\null }), there are natural equivalences
\begin{equations*}[rL]
  \Map_{\Mol(T)}\bigl(j_!(E',a'),(E,b)\bigr)
  &\;\simeq\;\Map_{(\Catn{n})_{T'/}}(E',E)
  \;\xleftarrow{\;\simeq\;}\;\Map_{(\Catn{n})_{T'/}}(E',S)\\
  &\;\simeq\;\Map_{\Mol(T')}\bigl((E',a'),j^!(E,b)\bigr),
\end{equations*}
proving $j_!\dashv j^!$.
Since $a\circ j\simeq j'\circ a'$ exhibits $(E',a')\simeq j^!(j_!(E',a'))$, the unit $\id\to j^!\circ j_!$ is an equivalence, so $(j^!)^*\colon\Fun(\Mol(T'),\cX)\xrightarrow{\simeq}\Fun^{\mathrm{loc}_j}(\Mol(T),\cX)$ is an equivalence.
By \lk{section*.2631}{Lemma\nobreakspace 23.2.2\null \nobreakspace\textup{{\textup  {(i)}}\null }}, $j^!\circ\operatorname{Retr}_n(j)^!\simeq(\operatorname{Retr}_n(j)\circ j)^!\simeq\id_{\Mol(T')}$.
Hence $(\operatorname{Retr}_n(j)^!)^*\circ(j^!)^*\simeq\id$, and $(\operatorname{Retr}_n(j)^!)^*$ is the inverse of $(j^!)^*$ on $\Fun^{\mathrm{loc}_j}(\Mol(T),\cX)$.
\end{proof}

\begin{lemma}[Natural automorphisms of $\Mol(-)$ are detected on active arrows]
\label{lem:edict-reedy-lift}
Let $n\geq0$ (\lk{notation.23.2.4}{Notation\nobreakspace 23.2.4\null }).
The restriction map
\[
  r_{\Act}\colon\Aut_{\Fun(\Theta_n^{\op},\CatInf)}\bigl(\Mol(-)\bigr)
  \longrightarrow
  \Aut_{\Fun((\Theta_n^{\Act})^{\op},\CatInf)}\bigl(\Mol(-)|_{\Act}\bigr)
\]
is a monomorphism of spaces.
Let $\alpha_0\in\Aut_{\Fun((\Theta_n^{\Act})^{\op},\CatInf)}(\Mol(-)|_{\Act})$, and suppose that for every inert arrow $j\colon T_1\inertto T_0$ in $\Theta_n$, there exists an equivalence $j^!\circ\alpha_{0,T_0}\simeq\alpha_{0,T_1}\circ j^!$ in $\Fun(\Mol(T_0),\Mol(T_1))$.
Then $\alpha_0$ lies in the image of $r_{\Act}$.
\end{lemma}
\begin{proof}[prf:edict-reedy-lift]
For every arrow $g$ in $\Theta_n$, write $g=j_g\circ a_g$ for its unique active--inert factorization (\lk{lemma.5.3.11}{Lemma\nobreakspace 5.3.11\null }).
We express the two natural-transformation spaces as ends and restrict to the subfunctor of inert-localizing maps.

\emph{Step~1: both mapping spaces are limits of $E$ over twisted-arrow categories.}
Let $\mathcal T=\TwAr(\Theta_n^{\op})$ be the twisted-arrow $1$-category whose objects are arrows $f\colon T_1\to T_0$ in $\Theta_n$.
Its morphisms $(u,v)\colon f\to f'$ are pairs
\[
  u\colon T'_1\to T_1,\qquad v\colon T_0\to T'_0,
  \qquad v\circ f\circ u=f',
\]
with composition $(u_2,v_2)\circ(u_1,v_1)=(u_1\circ u_2,v_2\circ v_1)$.
Define $E\colon\mathcal T\to\Spa$ by
\[
  E(f)=\Map_{\CatInf}\bigl(\Mol(T_0),\Mol(T_1)\bigr),
  \qquad
  E(u,v)(\Phi)=u^!\circ\Phi\circ v^!.
\]
Let $\mathcal A=\TwAr((\Theta_n^{\Act})^{\op})\to\mathcal T$ be the subcategory of active arrows and active pairs $(u,v)$.
Under our left-fibration convention, $\Tw(\cC)^{\op}=\TwAr(\cC)$ in \cite[{Proposition~5.1}]{HGN17}, giving the equivalences
\begin{equations*}[rL]
  \Map_{\Fun(\Theta_n^{\op},\CatInf)}\bigl(\Mol(-),\Mol(-)\bigr)
  &\simeq\lim_{\mathcal T}E,\\
  \Map_{\Fun((\Theta_n^{\Act})^{\op},\CatInf)}\bigl(\Mol(-)|_{\Act},\Mol(-)|_{\Act}\bigr)
  &\simeq\lim_{\mathcal A}(E|_{\mathcal A}).
\end{equations*}

\emph{Step~2: $\lim_{\mathcal T}E^{\mathrm{loc}}\xrightarrow{\simeq}\lim_{\mathcal T}E$, and $\alpha_0$ lies in $\lim_{\mathcal A}(E^{\mathrm{loc}}|_{\mathcal A})$.}
For each $f\colon T_1\to T_0$ in $\mathcal T$, let $E^{\mathrm{loc}}(f)\subseteq E(f)$ be the union of path components of functors $\Phi\colon\Mol(T_0)\to\Mol(T_1)$ such that, for every inert $k\colon S\inertto T_1$, the composite $k^!\circ\Phi\colon\Mol(T_0)\to\Mol(S)$ inverts $\operatorname{Inv}(j_{f\circ k}^!)$ (\lk{lemma.23.2.6}{Lemma\nobreakspace 23.2.6\null }).
For every $(u,v)\colon f\to f'$ in $\mathcal T$ and inert $k'\colon S'\inertto T'_1$, put $k=j_{u\circ k'}$.
The factorizations
\[
  u\circ k'=k\circ a_{u\circ k'},\qquad
  f\circ k=j_{f\circ k}\circ a_{f\circ k},\qquad
  v\circ j_{f\circ k}=j'\circ a'
\]
give $j_{f'\circ k'}=j'$ and $j_{f\circ k}^!\circ v^!\simeq(a')^!\circ(j')^!$.
Consequently, $v^!(\operatorname{Inv}((j')^!))\subseteq\operatorname{Inv}(j_{f\circ k}^!)$; hence $E(u,v)(E^{\mathrm{loc}}(f))\subseteq E^{\mathrm{loc}}(f')$.
Thus $E^{\mathrm{loc}}\longmono E$ is a subfunctor in $\Fun(\mathcal T,\Spa)$.

Every $\gamma\in\Map_{\Fun(\Theta_n^{\op},\CatInf)}(\Mol(-),\Mol(-))$ evaluates at $f$ to $\Phi_f\simeq\gamma_{T_1}\circ f^!$, so $k^!\circ\Phi_f\simeq\gamma_S\circ a_{f\circ k}^!\circ j_{f\circ k}^!$ inverts $\operatorname{Inv}(j_{f\circ k}^!)$.
Hence
\[
  \lim_{\mathcal T}E^{\mathrm{loc}}\xrightarrow{\;\simeq\;}\lim_{\mathcal T}E
  \simeq\Map_{\Fun(\Theta_n^{\op},\CatInf)}\bigl(\Mol(-),\Mol(-)\bigr).
\]
Every $\alpha_0$ satisfying the pointwise hypothesis evaluates at $a\in\mathcal A$ to $a^!\circ\alpha_{0,T_0}$.
For an inert $k\colon S\inertto T_1$, letting $R$ be the active image of $a\circ k$, the composite $k^!\circ a^!\circ\alpha_{0,T_0}\simeq a_{a\circ k}^!\circ\alpha_{0,R}\circ j_{a\circ k}^!$ inverts $\operatorname{Inv}(j_{a\circ k}^!)$.
Thus $\alpha_0$ lies in the image of the monomorphism
\[
  \lim_{\mathcal A}(E^{\mathrm{loc}}|_{\mathcal A})\longmono\lim_{\mathcal A}(E|_{\mathcal A})
  \simeq\Map_{\Fun((\Theta_n^{\Act})^{\op},\CatInf)}\bigl(\Mol(-)|_{\Act},\Mol(-)|_{\Act}\bigr).
\]

\emph{Step~3: $\lim_{\mathcal T}E^{\mathrm{loc}}\xrightarrow{\simeq}\lim_{\mathcal A}(E^{\mathrm{loc}}|_{\mathcal A})$.}
Factor $\mathcal A\xrightarrow{\kappa}\mathcal W\xrightarrow{\lambda}\mathcal T$, where $\mathcal W\hookrightarrow\mathcal T$ is the full subcategory on active arrows $a\colon T_1\actto T_0$.
Every morphism $(u,v)\colon a\to a'$ in $\mathcal W$ has $v\circ a\circ u=a'$ active, so $v$ is active by \lk{lemma.23.2.3}{Lemma\nobreakspace 23.2.3\null }.
\begin{enumerate}[label=\textup{(\arabic*)}]
  \item \emph{$E^{\mathrm{loc}}$ is right Kan extended along $\lambda\colon\mathcal W\hookrightarrow\mathcal T$.}
  For every $f=j_f\circ a_f$ in $\mathcal T$ with active $a_f\colon T_1\actto R_f$ and inert $j_f\colon R_f\inertto T_0$, put
  \[
    O_f=\bigl(a_f,\id_{T_1},\operatorname{Retr}_n(j_f)\bigr)\in f/\mathcal W
  \]
  (\lk{section*.2631}{Lemma\nobreakspace 23.2.2\null \nobreakspace\textup{{\textup  {(i)}}\null }}).
  For every $(b,u,v)\in f/\mathcal W$ ($v\circ j_f\circ a_f\circ u=b$ active), $w=v\circ j_f$ is active by \lk{lemma.23.2.3}{Lemma\nobreakspace 23.2.3\null }, so \lk{section*.2633}{Lemma\nobreakspace 23.2.2\null \nobreakspace\textup{{\textup  {(iii)}}\null }} forces $v=w\circ\operatorname{Retr}_n(j_f)$ uniquely; hence $(u,w)$ is the unique morphism $O_f\to(b,u,v)$ in $f/\mathcal W$, making $O_f$ strictly initial in $f/\mathcal W$.
  Testing $k=\id_{T_1}$ places $E^{\mathrm{loc}}(f)\subseteq\Map^{\mathrm{loc}_{j_f}}(\Mol(T_0),\Mol(T_1))$, so $(\operatorname{Retr}_n(j_f)^!)^*$ has inverse $(j_f^!)^*$ (\lk{lemma.23.2.6}{Lemma\nobreakspace 23.2.6\null }).
  For every $\Psi\in E^{\mathrm{loc}}(a_f)$ and inert $k\colon S\inertto T_1$, we have $j_{f\circ k}=j_f\circ j_{a_f\circ k}$, so $j_f^!(\operatorname{Inv}(j_{f\circ k}^!))\subseteq\operatorname{Inv}(j_{a_f\circ k}^!)$ and hence $\Psi\circ j_f^!\in E^{\mathrm{loc}}(f)$.
  Thus the comparison
  \[
    E^{\mathrm{loc}}(O_f)=(\operatorname{Retr}_n(j_f)^!)^*\colon
    E^{\mathrm{loc}}(f)\xrightarrow{\;\simeq\;}E^{\mathrm{loc}}(a_f)
    \simeq\lim_{f/\mathcal W}(E^{\mathrm{loc}}|_{\mathcal W})
  \]
  is an equivalence (\cite[{Theorem~7.2.3.1, \href{https://kerodon.net/tag/02NY}{Tag\nobreakspace 02NY}}]{Lur18}).
  By \cite[{Definition~7.3.2.1, \href{https://kerodon.net/tag/02YQ}{Tag\nobreakspace 02YQ}}]{Lur18} and the duals of \cite[{Corollary~7.3.8.17, \href{https://kerodon.net/tag/0319}{Tag\nobreakspace 0319}}]{Lur18} and \cite[{Corollary~7.3.8.19, \href{https://kerodon.net/tag/031B}{Tag\nobreakspace 031B}}]{Lur18}, $\lim_{\mathcal T}E^{\mathrm{loc}}\xrightarrow{\simeq}\lim_{\mathcal W}(E^{\mathrm{loc}}|_{\mathcal W})$.
  \item \emph{$\kappa\colon\mathcal A\to\mathcal W$ is initial.}
  Fix $a'\colon T'_1\actto T'_0$ in $\mathcal W$.
  An object $x=(a,u,v)$ of $\kappa/a'$ has $a\colon T_1\actto T_0$ and $v\colon T_0\actto T'_0$ active and $u\colon T'_1\to T_1$ with $v\circ a\circ u=a'$; a morphism $(\alpha,\beta)\colon(a,u,v)\to(\tilde a,\tilde u,\tilde v)$ has $\alpha,\beta$ active with $\beta\circ a\circ\alpha=\tilde a$, $\alpha\circ\tilde u=u$, and $\tilde v\circ\beta=v$.
  Factoring $u=j_u\circ a_u$, the arrow $b_x=v\circ a\circ j_u$ is active by \lk{lemma.23.2.3}{Lemma\nobreakspace 23.2.3\null } (since $b_x\circ a_u=a'$), and for every morphism $(\alpha,\beta)$, factoring $\alpha\circ j_{\tilde u}=j'\circ\alpha'$ forces $j'=j_u$ and $\alpha'\circ a_{\tilde u}=a_u$ by uniqueness of active--inert factorizations in $\Theta_n$.
  Define endofunctors $\Xi_1(a,u,v)=(v\circ a,u,\id_{T'_0})$ (with $\Xi_1(\alpha,\beta)=(\alpha,\id_{T'_0})$) and $\Xi_2(a,u,v)=(b_x,a_u,\id_{T'_0})$ (with $\Xi_2(\alpha,\beta)=(\alpha',\id_{T'_0})$) on $\kappa/a'$.
  Then there is a three-step natural zigzag on $\kappa/a'$:
  \[
    \id_{\kappa/a'}
    \xRightarrow{\;(\id_{T_1},v)\;}
    \Xi_1
    \xLeftarrow{\;(\operatorname{Retr}_n(j_u),\id_{T'_0})\;}
    \Xi_2
    \xRightarrow{\;(a_u,\id_{T'_0})\;}
    \const_{(a',\id_{T'_1},\id_{T'_0})},
  \]
  where $(\operatorname{Retr}_n(j_u),\id_{T'_0})$ lies in $\kappa/a'$ by \lk{lemma.23.2.2}{Lemma\nobreakspace 23.2.2\null }\lk{section*.2631}{\textup{{\textup  {(i)}}\null }}, \lk{section*.2633}{\textup{{\textup  {(iii)}}\null }} and is natural by \lk{section*.2632}{Lemma\nobreakspace 23.2.2\null \nobreakspace\textup{{\textup  {(ii)}}\null }} applied to $\alpha\circ j_{\tilde u}=j_u\circ\alpha'$, while $(a_u,\id_{T'_0})$ is natural by $\alpha'\circ a_{\tilde u}=a_u$.
  Hence $\abs{N(\kappa/a')}\simeq\ast$ for all $a'\in\mathcal W$, so $\kappa$ is initial (\lk{section*.3053}{Proposition\nobreakspace A.1.3\null \nobreakspace\textup{{\textup  {(ii)}}\null }}), yielding $\lim_{\mathcal W}(E^{\mathrm{loc}}|_{\mathcal W})\xrightarrow{\simeq}\lim_{\mathcal A}(E^{\mathrm{loc}}|_{\mathcal A})$.
\end{enumerate}
Combining~\textup{(1)} and~\textup{(2)} shows that $r_{\Act}$ on endomorphisms is a monomorphism containing every such $\alpha_0$.
Because $(\Theta_n^{\Act})^{\op}\to\Theta_n^{\op}$ is bijective on objects and equivalences in functor categories are detected pointwise (\lk{proposition.A.1.6}{Proposition\nobreakspace A.1.6\null }), restricting to $\Aut$ yields the asserted monomorphism containing $\alpha_0$.
\end{proof}

\begin{lemma}[Connected families of $\Mol(-)$ are trivial on $\Mol_n$]
\label{lem:edict-connected-families-trivial}
Let $n\geq0$, let $P$ be a connected pointed space, and let $\widetilde M\colon P\to\Fun(\Theta_n^{\op},\CatInf)^{\simeq}$ satisfy $\widetilde M(\ast)\simeq\Mol(-)$ (\lk{notation.23.2.4}{Notation\nobreakspace 23.2.4\null }).
Then $\ev_{c_n}\circ\widetilde M\colon P\to B\!\Aut(\Mol_n)$ is nullhomotopic.
\end{lemma}
\begin{proof}[prf:edict-connected-families-trivial]
Applying the complete Segal nerve $G_\infty(-)_k=\Fun([k],-)^{\simeq}$ (\lk{theorem.A.3.6}{Theorem\nobreakspace A.3.6\null } at $n=1$) levelwise yields a $P$-diagram of functors $\Theta_n^{\op}\times\Delta^{\op}\to\Spa$ sending $\ast\in P$ to $(T,[k])\mapsto\Fun([k],\Mol(T))^{\simeq}\simeq\Map_{\Catn{n}}(T,\UChain{n}{k})$ (\lk{section*.1139}{Proposition\nobreakspace 9.2.11\null \nobreakspace\textup{{\textup  {(i)}}\null }}).
Since $\Free_n\hookrightarrow\Catn{n}\hookrightarrow\Seg(\Theta_n)\hookrightarrow\Fun(\Theta_n^{\op},\Spa)$ is fully faithful (\lk{section*.527}{Theorem\nobreakspace 5.4.1\null \nobreakspace\textup{{\textup  {(iii)}}\null }}) and $P$ is connected, this lifts uniquely to $C\colon P\times\Delta^{\op}\to\Free_n$ with $C(\ast,-)\simeq\UChain{n}{\bullet}$.
Write $\mathcal K$ for the category of simplicial free categories with inert initial-vertex operators and degreewise inert transformations from \lk{corollary.9.3.11}{Corollary\nobreakspace 9.3.11\null }.
The family $C$ takes values in $\mathcal K$: its basepoint is equivalent to $\UChain{n}{\bullet}$, whose initial-vertex operators are inert, and every arrow in $P$ acts by an equivalence, which is degreewise inert (\lk{section*.84}{Proposition\nobreakspace 1.2.15\null \nobreakspace\textup{{\textup  {(ii)}}\null }}).
Since $\UChain{n}{\bullet}$ is terminal in $\mathcal K$, the full subgroupoid on objects equivalent to it is contractible, so $C$ is equivalent as a $P$-diagram to the constant family on $\UChain{n}{\bullet}$.
Evaluating at $c_n\in\Theta_n$ trivializes the $P$-action on $G_\infty(\Mol_n)\simeq N_1(\Mol_n)\simeq\Map(c_n,\UChain{n}{\bullet})$ (\lk{corollary.9.2.15}{Corollary\nobreakspace 9.2.15\null }, \lk{corollary.3.1.17}{Corollary\nobreakspace 3.1.17\null }).
By full faithfulness of the complete Segal nerve (\lk{theorem.A.3.6}{Theorem\nobreakspace A.3.6\null } at $n=1$), the induced diagram $\ev_{c_n}\circ\widetilde M\colon P\to B\!\Aut(\Mol_n)$ is nullhomotopic.
\end{proof}

\begin{lemma}[Contractible fibre components and pointed lifts]
\label{lem:edict-connected-fibre-cover}
Let $f:(E,e)\to(B,b)$ be a map of connected pointed spaces and
let $F=\operatorname{fib}_b(f)$, pointed by $e$ and the specified
basepoint comparison. If the component $F_e$ is contractible,
then $f$ is $0$-truncated. If $K$ is a connected simply connected
pointed space and $u:(K,*)\to(B,b)$ is pointed, the space of lifts
of $u$ through $f$ with the specified value $e$ over $*$ is
contractible.
\end{lemma}
\begin{proof}[prf:edict-connected-fibre-cover]
Transport along loops in $B$ acts on $F$ by equivalences.
This action is transitive on $\pi_0 F$: for two fibre points,
choose a path between their images in the connected space $E$;
its projection, combined with the specified paths to $b$,
gives a loop at $b$ whose transport carries one fibre component
to the other. Therefore every component of $F$ is equivalent
to $F_e$ and is contractible. Thus $F$ is a $0$-truncated space.
Transport along paths in the connected base $B$ identifies all
other fibres with $F$, so $f$ is $0$-truncated.

The pullback $u^*E\to K$ is consequently a local system of
sets. To see its triviality, transport a fibre element from the
basepoint to any point of $K$. Any two such paths are homotopic
relative to endpoints because $K$ is simply connected; thus
they induce the same map of sets. All higher compatibilities
are unique, since the spaces of bijections between discrete
fibres are themselves discrete. This gives a trivialization
of the local system with its basepoint fibre.
Sections therefore correspond to maps from the connected
space $K$ to the discrete fibre $F$, and evaluation at the
basepoint is an equivalence from the space of sections to $F$.
Its homotopy fibre at the specified element $e$ is contractible,
which is the claimed space of pointed lifts.
\end{proof}

\begin{theorem}[$\Aut(\Mol_n)$ is homotopy discrete]
\label{thm:edict-higher-rigidity-upgrade}
For every $n\geq0$, $\Aut_0(\Mol_n)\simeq\ast$ and $Z(\Mol_n)\simeq\Omega_{\id}\Aut(\Mol_n)\simeq\ast$ (\lk{notation.23.1.2}{Notation\nobreakspace 23.1.2\null }); in particular, $\pi_k\Aut(\Mol_n)=0$ for all $k\geq1$.
\end{theorem}
\begin{proof}[prf:edict-higher-rigidity-upgrade]
Put $G_0=\Aut_0(\Mol_n)$.
Since $\Theta_n^{\Act}\hookrightarrow\Mol_n$ is replete full and $\Aut(\Theta_n^{\Act})$ is $0$-truncated (\lk{lemma.23.1.4}{Lemma\nobreakspace 23.1.4\null }), $G_0\to\Aut(\Theta_n^{\Act})$ is contractibly nullhomotopic.
Let
\[
  \widetilde M_0\colon BG_0\longrightarrow\bigl(\Fun((\Theta_n^{\Act})^{\op},\CatInf)^{\simeq}\bigr)_{[\Mol(-)|_{\Act}]}
\]
be the map classifying the action of $G_0$ on $\Mol(T)\simeq(\Mol_n)_{T/}$ ($T\in\Theta_n$; \lk{lemma.23.2.5}{Lemma\nobreakspace 23.2.5\null }), and let
\[
  f\colon\bigl(\Fun(\Theta_n^{\op},\CatInf)^{\simeq}\bigr)_{[\Mol(-)]}
  \longrightarrow
  \bigl(\Fun((\Theta_n^{\Act})^{\op},\CatInf)^{\simeq}\bigr)_{[\Mol(-)|_{\Act}]}
\]
be the restriction map.
By \lk{lemma.23.2.7}{Lemma\nobreakspace 23.2.7\null } at $\alpha_0=\id_{\Mol(-)|_{\Act}}$, we have $\Omega_{\Mol(-)}(\fib_{\Mol(-)|_{\Act}}(f))\simeq\fib_{\id}(\Omega f)\simeq\ast$, so the basepoint component of $\fib_{\Mol(-)|_{\Act}}(f)$ is contractible.
Since $G_0$ is connected, $\pi_1(BG_0)=\pi_0(G_0)=0$.
By \lk{lemma.23.2.9}{Lemma\nobreakspace 23.2.9\null }, $f$ is $0$-truncated and the space of lifts of $\widetilde M_0$ with value $\Mol(-)$ at the basepoint is contractible.
Choose a lift $\widetilde M\colon BG_0\to\Fun(\Theta_n^{\op},\CatInf)^{\simeq}$ with that basepoint value.
Applying \lk{lemma.23.2.8}{Lemma\nobreakspace 23.2.8\null } with $P=BG_0$ shows that the $1$-connected cover $BG_0\to B\!\Aut(\Mol_n)$ is nullhomotopic.
Hence $BG_0\simeq\ast$, so $G_0\simeq\ast$ and $Z(\Mol_n)\simeq\Omega_{\id}\Aut(\Mol_n)\simeq\ast$.
\end{proof}

\begin{proposition}[Autoequivalences compatible with inert restrictions are trivial]
\label{prop:edict-identity-criterion}
Let $n\geq0$, and let $\Phi\in\Aut(\Mol_n)$ satisfy $\Phi|_{\Theta_n^{\Act}}\simeq\id_{\Theta_n^{\Act}}$.
For each $T\in\Theta_n$, write $\alpha_{\Phi,T}\in\Aut(\Mol(T))$ for the autoequivalence induced by $\Phi$ through the undercategory equivalence $\Mol(T)\simeq(\Mol_n)_{T/}$ of \lk{lemma.23.2.5}{Lemma\nobreakspace 23.2.5\null }; these assemble into $\alpha_\Phi\in\Aut_{\Fun((\Theta_n^{\Act})^{\op},\CatInf)}(\Mol(-)|_{\Act})$.
If for every inert arrow $j\colon T'\inertto T$ in $\Theta_n$ there exists an equivalence $j^!\circ\alpha_{\Phi,T}\simeq\alpha_{\Phi,T'}\circ j^!$ in $\Fun(\Mol(T),\Mol(T'))$, then $\Phi\simeq\id_{\Mol_n}$.
\end{proposition}
\begin{proof}[prf:edict-identity-criterion]
The autoequivalence $\alpha_\Phi$ satisfies the hypothesis of \lk{lemma.23.2.7}{Lemma\nobreakspace 23.2.7\null }, hence lifts to
\[
\widetilde\alpha_\Phi\in\Aut_{\Fun(\Theta_n^{\op},\CatInf)}(\Mol(-)).
\]
This defines a diagram $\widetilde M\colon B\Z\to\Fun(\Theta_n^{\op},\CatInf)^{\simeq}$ with $\widetilde M(\ast)=\Mol(-)$ whose evaluation at $c_n$ classifies the $\Z$-action generated by $\Phi$ on $\Mol_n$.
Applying \lk{lemma.23.2.8}{Lemma\nobreakspace 23.2.8\null } with $P=B\Z$ trivializes this action, yielding $\Phi\simeq\id_{\Mol_n}$.
\end{proof}

\begin{corollary}[Uniqueness of the escape equivalence]
\label{cor:edict-escape-uniqueness}
For every $n\geq0$, the space of pairs consisting of an equivalence $F\colon\PastR[+]{n}\xrightarrow{\simeq}\Mol_n^+$ and an equivalence $F|_{(\PastR[+]{n})^{\Act}}\simeq\mol$ of functors $\PastR{n}\to\Mol_n^+$ is contractible.
\end{corollary}
\begin{proof}[prf:edict-escape-uniqueness]
Every autoequivalence of $\Mol_n^+$ preserves active morphisms (\lk{corollary.23.1.17}{Corollary\nobreakspace 23.1.17\null }), and $\Mol_n=(\Mol_n^+)^{\Act}\to\Mol_n^+$ is a monomorphism containing all equivalences (\lk{theorem.7.1.41}{Theorem\nobreakspace 7.1.41\null } for $n\geq1$ and \lk{convention.7.1.47}{Convention\nobreakspace 7.1.47\null } for $n=0$).
Composing with $\mol^{-1}\colon\Mol_n^+\xrightarrow{\simeq}\PastR[+]{n}$ (\lk{theorem.19.7.2}{Theorem\nobreakspace 19.7.2\null }) therefore identifies this space of pairs with the homotopy fibre over $\id_{\Mol_n}$ of $\operatorname{res}_{\Act}\colon\Aut(\Mol_n^+)\to\Aut(\Mol_n)$.
By \lk{lemma.23.1.22}{Lemma\nobreakspace 23.1.22\null } and \lk{theorem.23.2.10}{Theorem\nobreakspace 23.2.10\null }, this homotopy fibre is $Z(\Mol_n)\simeq\ast$.
\end{proof}

\begin{lemma}[Coordinate reflections act on escape families and nested boxes]
\label{lem:edict-reflection-action}
Let $n\geq0$, and for $1\leq k\leq n$ let $r_k\colon\R^n\to\R^n$ reflect the $k$th coordinate (\lk{definition.16.3.1}{Definition\nobreakspace 16.3.1\null }).
Then each $r_k$ acts strictly by pullback on $\PastR[+]{n}$, preserving zooms (\lk{definition.18.4.4}{Definition\nobreakspace 18.4.4\null }), and on the strict nested-box complexes $\sNest$ (\lk{definition.17.1.21}{Definition\nobreakspace 17.1.21\null }), preserving boxes and collars, extending \lk{lemma.16.3.2}{Lemma\nobreakspace 16.3.2\null }.
Moreover, the resulting $(\Z/2)^n$-action on $\NestR{n}|_{\Delta^{\op}\times\Delta_{\inj}^{\op}}$ extends contractibly uniquely to a coherent $(\Z/2)^n$-action on the unital double Segal space $\NestR{n}$.
\end{lemma}
\begin{proof}[prf:edict-reflection-action]
For $n=0$, the group $(\Z/2)^0$ is trivial and all claims hold; assume $n\geq1$.
Put $G=(\Z/2)^n$, with $r_S=\prod_{k\in S}r_k$ for $S\subseteq\{1,\ldots,n\}$.
For every PL flag embedding $e\colon\R^n\to\R^n$ (\lk{definition.13.2.3}{Definition\nobreakspace 13.2.3\null }), $r_S\circ e\circ r_S$ is upper-triangular and strictly increasing in each coordinate: for $k\in S$ and $z_k<z'_k$, the inequality $-z_k>-z'_k$ gives $-e_k(-z_k,r_S(z)_{>k})<-e_k(-z'_k,r_S(z)_{>k})$.
In particular, conjugating a PL flag homeomorphism by $r_S$ yields a PL flag homeomorphism.
Each $r_S\colon\R^n\xrightarrow{\cong}\R^n$ preserves $\PLStrat$, open-skeleton submersion, flag-compact fibres (by conjugating the compactifying PL flag homeomorphism of \lk{definition.13.6.3}{Definition\nobreakspace 13.6.3\null } by $r_S$ and applying \lk{lemma.16.3.2}{Lemma\nobreakspace 16.3.2\null }), and rowwise skeleton properness (\lk{section*.1507}{Definition\nobreakspace 13.6.4\null \nobreakspace\textup{{\textup  {(2)}}\null }}, since $r_S$ preserves relative spatial dimensions and intertwines $\last_d$ with the homeomorphism of $\R^d$ reflecting the coordinates $x_k$ for $k\in S\cap\{n-d+1,\ldots,n\}$), so $r_S$ acts strictly by pullback on $\PastR[+]{n}$ (\lk{definition.13.6.4}{Definition\nobreakspace 13.6.4\null }).
Thus $r_S$ also preserves admissible PL flag charts and zooms (\lk{definition.18.3.1}{Definition\nobreakspace 18.3.1\null }, \lk{definition.18.4.4}{Definition\nobreakspace 18.4.4\null }).

On each coordinate box $B=\prod_{k=1}^n[a_k,b_k]$, the reflection $r_S$ fixes $[a_k,b_k]$ for $k\notin S$; for $k\in S$, it maps $[a_k,b_k]$ to $[-b_k,-a_k]$, reverses the $k$th normal direction, and carries the lower and upper $k$-faces of $B$ to the upper and lower $k$-faces of $r_S(B)$, respectively.
Hence $r_S$ preserves closed coordinate boxes, strict nesting, and two-sided normal collars, and for every $t\geq0$ satisfies $(r_S(B))^{+t}=r_S(B^{+t})$ (\lk{notation.17.1.2}{Notation\nobreakspace 17.1.2\null }, \lk{definition.17.1.6}{Definition\nobreakspace 17.1.6\null }, \lk{definition.17.1.21}{Definition\nobreakspace 17.1.21\null }).
In particular, $r_S$ acts strictly on $\sNest$.
Let $a,p\geq0$ and $(B_0,E)\in(\sNest_{a,0})_p$.
Since $r_S\circ\clamp_{\angles{B_0}}=\clamp_{\angles{r_S(B_0)}}\circ r_S$, the partitions $\operatorname{ext}(r_S^*E)$ and $r_S^*\operatorname{ext}(E)$ are both clamp-invariant beyond $r_S(B_0)$ (\lk{section*.2103}{Lemma\nobreakspace 17.1.39\null \nobreakspace\textup{{\textup  {(i)}}\null }}).
They restrict to $r_S^*E$ on $r_S(B_0)$, and $r_S(B_0)$ is fibrewise collared in both with a common width (\lk{section*.2093}{Lemma\nobreakspace 17.1.33\null \nobreakspace\textup{{\textup  {(ii)}}\null }}).
Hence $\operatorname{ext}(r_S^*E)=r_S^*\operatorname{ext}(E)$ by \lk{lemma.17.1.38}{Lemma\nobreakspace 17.1.38\null }.
Thus the action of $r_S$ on $\sNest$ commutes strictly with $u_0$ and $H_0$ (\lk{construction.17.1.44}{Construction\nobreakspace 17.1.44\null }).
By \lk{proposition.17.3.27}{Proposition\nobreakspace 17.3.27\null } and \lk{section*.1634}{Definition\nobreakspace 14.2.5\null \nobreakspace\textup{{\textup  {(2)}}\null }}, the induced $G$-action on $\NestR{n}|_{\Delta^{\op}\times\Delta_{\inj}^{\op}}$ is quasi-unital.
Applying $\Fun(BG,-)$ to the equivalence of \lk{section*.3096}{Proposition\nobreakspace A.4.2\null \nobreakspace\textup{{\textup  {(i)}}\null }} yields a contractible homotopy fibre over this quasi-unital action, providing a contractibly unique coherent $G$-action on the unital double Segal space $\NestR{n}$.
\end{proof}

\begin{construction}[Reflection and cell-reversal actions on $\Mol_n^+$]
\label{con:edict-reflection-actions}
Let $n\geq0$, set $G=(\Z/2)^n$, and for $S\subseteq\{1,\ldots,n\}$ write $r_S=\prod_{k\in S}r_k$ (\lk{lemma.23.2.13}{Lemma\nobreakspace 23.2.13\null }) and $(-)^{\opd{S}}$ for the composite of the cell-reversal involutions $(-)^{\opd{k}}$ ($k\in S$; \lk{definition.4.2.1}{Definition\nobreakspace 4.2.1\null }).
Conjugating the strict $G$-action on $\PastR[+]{n}$ (\lk{lemma.23.2.13}{Lemma\nobreakspace 23.2.13\null }) by the Escape Moduli equivalence $\mol\colon\PastR[+]{n}\xrightarrow{\simeq}\Mol_n^+$ (\lk{theorem.19.7.2}{Theorem\nobreakspace 19.7.2\null }) defines a homomorphism in $\mathsf{Grp}(\Spa)$,
\[
  \varphi_{\mathrm{refl}}\colon G\longrightarrow\Aut(\Mol_n^+),
  \qquad
  S\longmapsto\mol\circ r_S\circ\mol^{-1}.
\]
Because $\Aut^{\Inert}_\Theta(\Mol_n^+)\simeq(\Z/2)^n$ is discrete (\lk{theorem.23.1.6}{Theorem\nobreakspace 23.1.6\null }), the group homomorphism $S\mapsto(-)^{\opd{S}}$ defines a second homomorphism in $\mathsf{Grp}(\Spa)$,
\[
  \varphi_{\mathrm{rev}}\colon G\longrightarrow\Aut^{\Inert}_\Theta(\Mol_n^+)\hookrightarrow\Aut(\Mol_n^+).
\]
\end{construction}

\begin{theorem}[Duality is reflection on escaping diagrams]
\label{thm:edict-dualities}
Let $n\geq0$.
The homomorphisms $\varphi_{\mathrm{refl}}$ and $\varphi_{\mathrm{rev}}$ of \lk{construction.23.2.14}{Construction\nobreakspace 23.2.14\null } agree contractibly uniquely in $\Map_{\mathsf{Grp}(\Spa)}((\Z/2)^n,\Aut(\Mol_n^+))$.
In particular, there are equivalences
\[
  \mol\circ r_k\simeq(-)^{\opd{k}}\circ\mol
  \qquad(1\leq k\leq n)
\]
on $\PastR[+]{n}$ compatible with the $(\Z/2)^n$-action.
\end{theorem}
\begin{proof}[prf:edict-dualities]
For $n=0$, both homomorphisms are trivial; assume $n\geq1$.

\emph{Step~1: both homomorphisms land in $\Aut^{\Inert}_\Theta(\Mol_n^+)$.}
For $\varphi_{\mathrm{rev}}$ this holds by construction.
Let $S\subseteq\{1,\ldots,n\}$.
The involution $r_S$ preserves zooms (\lk{lemma.23.2.13}{Lemma\nobreakspace 23.2.13\null }) and acts on the Kan complexes $\PastR[+]{n}_1$, so it preserves and reflects inert morphisms (\lk{section*.2284}{Definition\nobreakspace 18.4.5\null \nobreakspace\textup{{\textup  {(2)}}\null }}).
It also carries grid diagrams to grid diagrams (\lk{definition.20.1.2}{Definition\nobreakspace 20.1.2\null }): $r_1$ sends $[m]_t(Y_1,\ldots,Y_m)$ to $[m]_{t'}(Y_m,\ldots,Y_1)$ with $t'=(-t_m<\cdots<-t_1)$, and for $k\geq2$, $r_k$ sends it to $[m]_t(r_{k-1}Y_1,\ldots,r_{k-1}Y_m)$ (\lk{definition.20.1.1}{Definition\nobreakspace 20.1.1\null }), so the claim follows by induction on $n$ from the unique diagram on $\R^0$.
By \lk{theorem.20.1.7}{Theorem\nobreakspace 20.1.7\null }, $\varphi_{\mathrm{refl}}(S)$ therefore carries $\Theta_n$ onto itself, so $\varphi_{\mathrm{refl}}$ lands in $\Aut^{\Inert}_\Theta(\Mol_n^+)$.
This is a union of path components of $\Aut(\Mol_n^+)$ containing the identity component, and it is discrete with $\pi_0\operatorname{res}_\Theta$ an isomorphism onto $(\Z/2)^n$ (\lk{notation.23.1.2}{Notation\nobreakspace 23.1.2\null }, \lk{theorem.23.1.6}{Theorem\nobreakspace 23.1.6\null }).
Since all path components of an $\infty$-group are equivalent, $\Aut(\Mol_n^+)$ is discrete.
Hence the space of identifications of $\varphi_{\mathrm{refl}}$ with $\varphi_{\mathrm{rev}}$ in $\Map_{\mathsf{Grp}(\Spa)}((\Z/2)^n,\Aut(\Mol_n^+))$ is empty or contractible, and it suffices to show $\varphi_{\mathrm{refl}}(S)=\varphi_{\mathrm{rev}}(S)$ in $\pi_0$ for every $S\subseteq\{1,\ldots,n\}$.

For every $0\leq a<n$, $c_a$ has trivial automorphism group (\lk{proposition.A.3.16}{Proposition\nobreakspace A.3.16\null }), and the inert arrows $c_a\inertto c_n$ in $\Mol_n^+$ are $\sigma_a^-$ and $\sigma_a^+$ (\lk{section*.2624}{Proposition\nobreakspace 23.1.20\null \nobreakspace\textup{{\textup  {(i)}}\null }}).
Hence every element of $\Aut^{\Inert}_\Theta(\Mol_n^+)$ permutes $\{\sigma_a^-,\sigma_a^+\}$.
The automorphism $\varphi_{\mathrm{rev}}(S)$ exchanges $\sigma_a^-$ and $\sigma_a^+$ if and only if $a+1\in S$ (\lk{section*.357}{Proposition\nobreakspace 4.2.2\null \nobreakspace\textup{{\textup  {(i)}}\null }}), so these $n$ permutations determine an element of $\Aut^{\Inert}_\Theta(\Mol_n^+)$.
It remains to show that $\varphi_{\mathrm{refl}}(S)$ induces the same permutations.

\emph{Step~2: two zooms represent $\sigma_a^-$ and $\sigma_a^+$.}
Fix $0\leq a<n$, and put $A=\GlobeR{a}{n}$ and $Y=\GlobeR{n}{n}$, so that $\mol A\simeq c_a$ and $\mol Y\simeq c_n$ (\lk{proposition.16.1.12}{Proposition\nobreakspace 16.1.12\null }).
For $\epsilon\in\{-1,1\}$, let $e_\epsilon\colon\R^n\to\R^n$ be the PL flag embedding that replaces the coordinate $x_{a+1}$ by $\epsilon+\varrho(x_{a+1})$ and fixes every other coordinate (\lk{notation.13.6.7}{Notation\nobreakspace 13.6.7\null }, \lk{definition.13.2.3}{Definition\nobreakspace 13.2.3\null }).
Since $\abs{\varrho}<1$, the coordinate $\epsilon+\varrho(x_{a+1})$ has the sign of $\epsilon$.
Hence the nonempty preimages under $e_\epsilon$ of the strata of $Y$ are the sets (\lk{definition.13.7.3}{Definition\nobreakspace 13.7.3\null })
\[
  \{x_1=\cdots=x_{b-1}=0,\ \pm x_b>0\}\quad(1\leq b\leq a),
  \qquad
  \{x_1=\cdots=x_a=0\}.
\]
These are the strata of $A$, so $e_\epsilon^*Y=A$, and $e_\epsilon$ is an admissible chart of $Y$ (\lk{definition.18.3.1}{Definition\nobreakspace 18.3.1\null }, \lk{proposition.13.7.4}{Proposition\nobreakspace 13.7.4\null }).
The zoom along $e_\epsilon$ with the median parameter (\lk{definition.18.4.4}{Definition\nobreakspace 18.4.4\null }, \lk{lemma.18.3.6}{Lemma\nobreakspace 18.3.6\null }) is an inert arrow (\lk{section*.2284}{Definition\nobreakspace 18.4.5\null \nobreakspace\textup{{\textup  {(2)}}\null }})
\[
  f_\epsilon=Z(e_\epsilon,\Med_{e_\epsilon})\colon A\inertto Y.
\]
On the codimension-$a$ strata, $f_\epsilon$ carries the point $0$ of $A$ to $e_\epsilon(0)$ (\lk{section*.2488}{Corollary\nobreakspace 20.5.6\null \nobreakspace\textup{{\textup  {(i)}}\null }}).
The points $e_{-1}(0)$ and $e_1(0)$ lie in the different strata $\{x_1=\cdots=x_a=0,\ \pm x_{a+1}>0\}$ of $Y$, so $f_{-1}$ and $f_1$ are not equivalent as arrows $A\to Y$.
Hence $\mol$ carries $\{f_{-1},f_1\}$ onto $\{\sigma_a^-,\sigma_a^+\}$ (\lk{theorem.19.7.2}{Theorem\nobreakspace 19.7.2\null }).

\emph{Step~3: $\varphi_{\mathrm{refl}}(S)$ exchanges $\sigma_a^-$ and $\sigma_a^+$ if and only if $a+1\in S$.}
Every $r_S$ preserves the stratifications $A$ and $Y$ (\lk{definition.13.7.3}{Definition\nobreakspace 13.7.3\null }).
Put $\delta=-1$ if $a+1\in S$ and $\delta=1$ otherwise.
Since $\varrho$ is odd, $r_S\circ e_\epsilon\circ r_S=e_{\delta\epsilon}$.
The median clamp of \lk{construction.18.1.4}{Construction\nobreakspace 18.1.4\null } is in each coordinate the median of three numbers, which is odd, so $r_S$ also conjugates $\Med_{e_\epsilon}$ to $\Med_{e_{\delta\epsilon}}$ (\lk{construction.18.3.5}{Construction\nobreakspace 18.3.5\null }).
Pulling back the zoom family of \lk{construction.18.3.3}{Construction\nobreakspace 18.3.3\null } along $r_S$ therefore gives
\[
  r_S^*f_\epsilon=f_{\delta\epsilon}\colon A\inertto Y.
\]
This proves the claim, and by Step~1, $\varphi_{\mathrm{refl}}$ and $\varphi_{\mathrm{rev}}$ agree contractibly uniquely.
\end{proof}

\begin{corollary}[Duality is reflection]
\label{cor:edict-compact-duality}
Let $n\geq0$, and let $G=(\Z/2)^n$ act on $\PastR{n}$ by $S\mapsto r_S$ (\lk{lemma.16.3.2}{Lemma\nobreakspace 16.3.2\null }) and on $\Mol_n$ by $S\mapsto(-)^{\opd{S}}$ (\lk{definition.4.2.1}{Definition\nobreakspace 4.2.1\null }, \lk{proposition.4.2.2}{Proposition\nobreakspace 4.2.2\null }).
Let $\mathrm{CSS}\subseteq\Fun(\Delta^{\op},\Spa)$ denote the full subcategory of complete Segal spaces.
Then $\mol\colon\PastR{n}\to\Mol_n$ (\lk{theorem.15.4.2}{Theorem\nobreakspace 15.4.2\null }) lifts to an equivalence in $\Fun(BG,\mathrm{CSS})$.
In particular, for every $1\leq j\leq n$,
\[
  \mol\circ r_j\simeq(-)^{\opd{j}}\circ\mol.
\]
\end{corollary}
\begin{proof}[prf:edict-compact-duality]
Both actions preserve active arrows (\lk{corollary.23.1.17}{Corollary\nobreakspace 23.1.17\null }).
Restrict the equivalence of the two actions in \lk{theorem.23.2.15}{Theorem\nobreakspace 23.2.15\null } to the active parts of the Escape Moduli equivalence (\lk{theorem.19.7.2}{Theorem\nobreakspace 19.7.2\null }).
The resulting underlying equivalence is the Compact Moduli equivalence.
Its restricted actions are the stated coordinate reflections and cell reversals.
Since $\Aut(\Mol_n)$ is discrete by \lk{theorem.23.2.10}{Theorem\nobreakspace 23.2.10\null }, the coherence agrees with that of the two stated actions.
\end{proof}

\section{Full automorphism groups}\label{sec:edict-full-automorphisms}

The cell reversals are the only symmetries of the theory: every autoequivalence of $\Mol_n$, $\Mol_n^+$, $\PastR{n}$, or $\PastR[+]{n}$ is a product of cell reversals, respectively of coordinate reflections (\lk{theorem.23.3.22}{Theorem\nobreakspace 23.3.22\null }).
The centres satisfy $Z(\Mol_n)\simeq Z(\Mol_n^+)\simeq\ast$ (\lk{theorem.23.3.22}{Theorem\nobreakspace 23.3.22\null }).
Thus an autoequivalence amounts to a choice, for each $0\leq a<n$, of a permutation of the two faces $\sigma_a^-,\sigma_a^+\colon c_a\inertto c_n$ (\lk{corollary.23.3.23}{Corollary\nobreakspace 23.3.23\null }).
The classification is not needed for comparisons: a comparison that only needs the action of reflections on globes follows from \lk{theorem.23.1.6}{Theorem\nobreakspace 23.1.6\null } and \lk{theorem.23.2.15}{Theorem\nobreakspace 23.2.15\null }.
For $\Mol_n^+$, the subgroup computed in \lk{theorem.23.1.6}{Theorem\nobreakspace 23.1.6\null } is the whole group, because every autoequivalence preserves inert arrows and $\Theta_n$ (\lk{proposition.23.1.16}{Proposition\nobreakspace 23.1.16\null }, \lk{proposition.23.1.21}{Proposition\nobreakspace 23.1.21\null }).

For $\Mol_n$, we prove $\pi_0\Aut(\Mol_n)\cong(\Z/2)^n$ by induction on $n$, using \lk{proposition.23.2.11}{Proposition\nobreakspace 23.2.11\null }.
Let $n\geq2$ and $\Phi\in\Aut(\Mol_n)$.
By \lk{proposition.23.3.3}{Proposition\nobreakspace 23.3.3\null } and the induction hypothesis, we may compose $\Phi$ with reversals $\opd{k}$, $k<n$, so that it restricts to the identity of $\walkingid^*\Mol_{n-1}$.
After a further composition with $\opd{n}$, if necessary, it fixes every $c_n\circ_i c_n$ with its projections (\lk{proposition.23.3.8}{Proposition\nobreakspace 23.3.8\null }).
Such a $\Phi$ fixes atoms and boundaries (\lk{proposition.23.3.13}{Proposition\nobreakspace 23.3.13\null }) and commutes with every $\circ_i$ (\lk{proposition.23.3.20}{Proposition\nobreakspace 23.3.20\null }).

\needspace{7\baselineskip}
\begin{construction}[Boundary padding functors]
\label{con:edict-boundary-left-adjoints}
For $k\geq1$, define the boundary padding functors $\operatorname{pad}^-,\operatorname{pad}^+\colon\Mol_k\to\partial\Mol_{k+1}$ and $\operatorname{pad}^0\colon\partial\Mol_k\to\partial\Mol_{k+1}$ by
\[
  \operatorname{pad}^-(R)=\bigl(R,\At(\partial R)\bigr),
  \qquad
  \operatorname{pad}^+(R)=\bigl(\At(\partial R),R\bigr),
  \qquad
  \operatorname{pad}^0(\sigma)=\bigl(\At(\sigma),\At(\sigma)\bigr).
\]
For $n\geq2$ and $1\leq i<n$, define $\Lambda^\mp_{i,n}\colon\Mol_i\to\Mol_n$ as the composite
\[
  \Lambda^\mp_{i,n}=\At\circ(\operatorname{pad}^0)^{n-i-1}\circ\operatorname{pad}^\mp\colon
  \Mol_i\longrightarrow\partial\Mol_{i+1}\longrightarrow\cdots\longrightarrow\partial\Mol_n\longrightarrow\Mol_n.
\]
\end{construction}

\begin{lemma}[Boundary left adjoints are fully faithful]
\label{lem:edict-boundary-left-adjoints}
Let $k\geq1$.
The functors $\operatorname{pad}^-$, $\operatorname{pad}^+$, and $\operatorname{pad}^0$ of \lk{construction.23.3.1}{Construction\nobreakspace 23.3.1\null } are fully faithful left adjoints to $\pr_1,\pr_2\colon\partial\Mol_{k+1}\to\Mol_k$ and $\partial_{\partial}\colon\partial\Mol_{k+1}\to\partial\Mol_k$, respectively.
Consequently, for $n\geq2$ and $1\leq i<n$, the functor $\Lambda^\mp_{i,n}\colon\Mol_i\hookrightarrow\Mol_n$ is a fully faithful left adjoint to $\partial_i^\mp\colon\Mol_n\to\Mol_i$.
\end{lemma}
\begin{proof}[prf:edict-boundary-left-adjoints]
By \lk{section*.276}{Theorem\nobreakspace 3.2.3\null \nobreakspace\textup{{\textup  {(ii)}}\null }}, $\partial\Mol_{k+1}\simeq\Mol_k\times_{\partial\Mol_k}\Mol_k$.
For $R\in\Mol_k$ and $(X_-,X_+)\in\partial\Mol_{k+1}$, full faithfulness of $\At\dashv\partial$ (\lk{theorem.3.3.3}{Theorem\nobreakspace 3.3.3\null }) cancels the second factor of $\Map_{\partial\Mol_{k+1}}(\operatorname{pad}^-(R),(X_-,X_+))$, giving a natural equivalence with $\Map_{\Mol_k}(R,X_-)$ and invertible unit $R\xrightarrow{\simeq}\pr_1(\operatorname{pad}^-(R))$.
The identical cancellation in the first factor establishes $\operatorname{pad}^+\dashv\pr_2$, and cancelling both factors establishes $\operatorname{pad}^0\dashv\partial_{\partial}$, each fully faithful.
Composing these fully faithful left adjoints with $\At\dashv\partial$ (\lk{theorem.3.3.3}{Theorem\nobreakspace 3.3.3\null }) shows that $\Lambda^\mp_{i,n}$ is a fully faithful left adjoint to $\partial_i^\mp$.
\end{proof}

\begin{proposition}[Autoequivalences of $\Mol_n$ fix $c_n$, $\mathsf b_n$, and $\walkingid^*\Mol_{n-1}$]
\label{prop:edict-normalize-identities}
Let $n\geq2$ and let $\Phi\in\Aut(\Mol_n)$.
Then $\Phi$ preserves $\walkingid^*\Mol_{n-1}$, fixes $\mathsf b_n$ and $c_n$, and satisfies $\#\Gen_n(\Phi(X))=\#\Gen_n(X)$ for every $X\in\Mol_n$.
\end{proposition}
\begin{proof}[prf:edict-normalize-identities]
\emph{Step~1: the minimal cosieves strictly containing $\{\tau_n\}$ are $\cC_1,\ldots,\cC_n$.}
Every nonempty cosieve of $\Mol_n$ contains the terminal object $\tau_n$.
Every $X\in\Mol_n\setminus\{\tau_n\}$ has $d=\dimeff(X)\in\{1,\ldots,n\}$, so $X\simeq(\walkingid^{n-d})^*(X_d)$ with $\#\Gen_d(X_d)\geq1$ (\lk{lemma.23.1.8}{Lemma\nobreakspace 23.1.8\null }), and maps to $\widetilde{\mathsf b}_d=(\walkingid^{n-d})^*\mathsf b_d$ (\lk{lemma.23.1.13}{Lemma\nobreakspace 23.1.13\null }).
Thus the minimal cosieves strictly containing $\{\tau_n\}$ are
\[
  \cC_d=\bigl\{(\walkingid^{n-d})^*(Y):Y\in\Mol_d,\ \partial Y\simeq(\tau_{d-1},\tau_{d-1})\bigr\}\cup\{\tau_n\}
  \qquad(1\leq d\leq n),
\]
with unique initial object $\widetilde{\mathsf b}_d$ in $\cC_d\setminus\{\tau_n\}$ (\lk{theorem.3.3.3}{Theorem\nobreakspace 3.3.3\null }).

\emph{Step~2: $P_{d,2}$ is the unique object of $\cC_d^{(2)}$ out of which every non-collapsing morphism is an equivalence.}
Fix $1\leq d\leq n$, let $\cC_d^{(2)}\hookrightarrow\cC_d$ be the full subcategory on objects $W$ with $\#\Map_{\cC_d}(W,\widetilde{\mathsf b}_d)=2$ (equivalently $\#\Gen_d(W)=2$), and call $f\colon W\to W'$ in $\cC_d^{(2)}$ \emph{non-collapsing} if $f^*\colon\Map_{\cC_d}(W',\widetilde{\mathsf b}_d)\to\Map_{\cC_d}(W,\widetilde{\mathsf b}_d)$ is bijective.
Every $W_1\in\Mol_d$ with $\partial W_1\simeq(\tau_{d-1},\tau_{d-1})$ and $\#\Gen_d(W_1)=1$ equals $\mathsf b_d$: a nontrivial identity splitting of $W_1$ (\lk{section*.2604}{Lemma\nobreakspace 23.1.10\null \nobreakspace\textup{{\textup  {(ii)}}\null }}) would produce a generator in $\partial_{d-1}^-W_1$.
Set $P_{d,2}=\widetilde{\mathsf b}_d\circ_0\widetilde{\mathsf b}_d\in\cC_d^{(2)}$.
\begin{enumerate}[label=\textup{(\alph*)}]
  \item Given a non-collapsing $f\colon P_{d,2}\to W=(\walkingid^{n-d})^*(W_0)$, \lk{section*.277}{Theorem\nobreakspace 3.2.3\null \nobreakspace\textup{{\textup  {(iii)}}\null }} lifts $f$ to $(W_1,W_2)\in\Cut_0(W_0)$ with $f_r\colon\mathsf b_d\to W_r$ ($r=1,2$) on which $f^*=f_1^*\amalg f_2^*$.
  Bijectivity forces $\#\Gen_d(W_r)=1$ and $\partial W_r\simeq(\tau_{d-1},\tau_{d-1})$, hence $W_r\simeq\mathsf b_d$ and $f_r\in\Map(\mathsf b_d,\mathsf b_d)\simeq\ast$ is an equivalence, so $f\simeq f_2\circ_0 f_1$ is an equivalence.
  \item Conversely, for every $W=(\walkingid^{n-d})^*(W_0)\in\cC_d^{(2)}$, writing $W_0\simeq W_2\circ_{d-1}W_1$ with $\#\Gen_d(W_r)=1$ (\lk{section*.2605}{Lemma\nobreakspace 23.1.10\null \nobreakspace\textup{{\textup  {(iii)}}\null }}), the unique maps $g_r\colon W_r\to\mathsf b_d$ glue to $g_2\circ_{d-1}g_1\colon W_0\to\mathsf b_d\circ_{d-1}\mathsf b_d$, whose image under $(\walkingid^{n-d})^*$ is a non-collapsing map $W\to\widetilde{\mathsf b}_d\circ_{d-1}\widetilde{\mathsf b}_d\simeq P_{d,2}$ (\lk{lemma.23.1.9}{Lemma\nobreakspace 23.1.9\null }, \lk{lemma.1.1.33}{Lemma\nobreakspace 1.1.33\null }).
  This map is not an equivalence whenever $W\not\simeq P_{d,2}$.
\end{enumerate}

\emph{Step~3: $\Aut_{\Mol_n}(P_{d,2})\simeq\Omega\R P^{d-1}$ determines $d$.}
By \lk{section*.278}{Theorem\nobreakspace 3.2.3\null \nobreakspace\textup{{\textup  {(iv)}}\null }} and \lk{section*.2550}{Proposition\nobreakspace 21.1.21\null \nobreakspace\textup{{\textup  {(ii)}}\null }} for $d\geq2$ (and \lk{corollary.3.3.21}{Corollary\nobreakspace 3.3.21\null } for $d=1$), we have $\Aut_{\Mol_n}(P_{d,2})\simeq\Omega\R P^{d-1}$.
Its homotopy groups distinguish all $d\in\{1,\ldots,n\}$:
\begin{enumerate}[label=\textup{(\alph*)}]
  \item for $d=1$, $\Omega\R P^0\simeq\ast$;
  \item for $d=2$, $\pi_0(\Omega\R P^1)\cong\Z$;
  \item for $d\geq3$, $\pi_0(\Omega\R P^{d-1})\cong\Z/2$, and the least $k\geq1$ with $\pi_k(\Omega\R P^{d-1})\neq0$ is $k=d-2$, where $\pi_{d-2}(\Omega\R P^{d-1})\cong\pi_{d-1}(S^{d-1})\cong\Z$ (\lk{corollary.21.1.22}{Corollary\nobreakspace 21.1.22\null }).
\end{enumerate}

\emph{Step~4: $\Phi(\cC_d)=\cC_d$ for every $d$, and the remaining invariances follow.}
Because $\Phi$ is an autoequivalence of $\Mol_n$, it permutes the minimal cosieves $\cC_1,\ldots,\cC_n$ of Step~1.
For each $1\leq d\leq n$, writing $\Phi(\cC_d)=\cC_{d'}$, Step~2 implies $\Phi(P_{d,2})\simeq P_{d',2}$, so $\Aut_{\Mol_n}(P_{d,2})\simeq\Aut_{\Mol_n}(P_{d',2})$.
By Step~3, $d'=d$, so $\Phi(\cC_d)=\cC_d$ for every $1\leq d\leq n$.
In particular, $\Phi$ fixes the initial object $\mathsf b_n$ of $\cC_n\setminus\{\tau_n\}$, fixes the initial object $c_n$ of $\Mol_n$, preserves the generator count $\#\Gen_n(X)=\#\Map_{\Mol_n}(X,\mathsf b_n)$ (\lk{lemma.23.1.13}{Lemma\nobreakspace 23.1.13\null }), and preserves the full subcategory (\lk{lemma.23.1.8}{Lemma\nobreakspace 23.1.8\null })
\[
  \{X\in\Mol_n:\Map_{\Mol_n}(X,\mathsf b_n)=\varnothing\}=\walkingid^*\Mol_{n-1}.
\]
\end{proof}

\begin{lemma}[$c_n\circ_i c_n$ has exactly two maps to $c_n$]
\label{lem:edict-binary-composite-projections}
For every $n\geq2$ and every $0\leq i<n$,
\[
  \Map_{\Mol_n}(c_n\circ_i c_n,c_n)\;\simeq\;\Cut_i(c_n)\;\simeq\;S^0,
\]
whose two points are the unit projections $r_{i,n}^+$ (collapsing the second factor) and $r_{i,n}^-$ (collapsing the first factor) of \lk{section*.66}{Proposition\nobreakspace 1.1.28\null \nobreakspace\textup{{\textup  {(iii)}}\null }\nobreakspace\textup{{\textup  {(d)}}\null }}.
\end{lemma}
\begin{proof}[prf:edict-binary-composite-projections]
Since $c_n$ is an $n$-atom with mark $\id_{c_n}$, \lk{lemma.23.1.12}{Lemma\nobreakspace 23.1.12\null } gives $\Map_{\Mol_n}(c_n\circ_i c_n,c_n)\simeq\Cut_i(c_n)\simeq S^0$, and its two points are $r_{i,n}^+$ and $r_{i,n}^-$ by \lk{lemma.23.1.11}{Lemma\nobreakspace 23.1.11\null }.
\end{proof}

\begin{notation}[Binary composites of globes, whiskerings, and fixed projections]
\label{not:edict-binary-composites}
Let $n\geq2$ and $0\leq i<n$, with $\cD_i=\Mol_n\times_{\Mol_i}\Mol_n$ as in \lk{notation.7.1.14}{Notation\nobreakspace 7.1.14\null }.
Write $\operatorname{flat}_n\colon c_n\actto\walkingid^*c_{n-1}$ for the unique active map.
Write $p_{i,1},p_{i,2}\colon c_n\circ_i c_n\to c_n$ for the two points of $\Map_{\Mol_n}(c_n\circ_i c_n,c_n)\simeq S^0$ (\lk{lemma.23.3.4}{Lemma\nobreakspace 23.3.4\null }), with $p_{i,1}$ collapsing the second factor and $p_{i,2}$ collapsing the first.
For $i<n-1$, write $p_{i,1}^{(n-1)},p_{i,2}^{(n-1)}\colon c_{n-1}\circ_i c_{n-1}\to c_{n-1}$ for the analogous projections, and set
\[
  A_1=\walkingid^*c_{n-1}\circ_i c_n,
  \qquad
  A_2=c_n\circ_i\walkingid^*c_{n-1}
  \qquad\text{in }\Mol_n.
\]
Write $\operatorname{whisk}_1,\operatorname{whisk}_2\colon\Mol_n\to\cD_i$ for the functors
\[
  \operatorname{whisk}_1(W)=\bigl(W,(\walkingid^{n-i})^*\partial_i^+W\bigr),
  \qquad
  \operatorname{whisk}_2(W)=\bigl((\walkingid^{n-i})^*\partial_i^-W,W\bigr).
\]
Say that $\Phi\in\Aut(\Mol_n)$ \emph{fixes $c_n\circ_i c_n$ with its projections} if there exists an equivalence $H_i\colon\Phi(c_n\circ_i c_n)\xrightarrow{\simeq}c_n\circ_i c_n$ in $\Mol_n$ satisfying $p_{i,r}\circ H_i\simeq\Phi(p_{i,r})$ for $r=1,2$ (under the unique equivalence $\Phi(c_n)\simeq c_n$ of the initial object).
When $\Phi$ fixes $c_n\circ_i c_n$, write $\widetilde\Phi_i\in\Aut(\cD_i)$ for the autoequivalence induced by $\Phi$ through $\cD_i\simeq(\Mol_n)_{(c_n\circ_i c_n)/}$ (\lk{lemma.23.2.5}{Lemma\nobreakspace 23.2.5\null }).
\end{notation}

\begin{lemma}[Fibres of $(\operatorname{flat}_n)_*$ on one-generator molecules]
\label{lem:edict-collapse-fibres}
Let $n\geq2$, and let $P\in\Mol_n$ satisfy $\#\Gen_n(P)=1$.
Then $(\operatorname{flat}_n)_*\colon\Map_{\Mol_n}(P,c_n)\to\Map_{\Mol_n}(P,\walkingid^*c_{n-1})$ has $(-1)$-truncated fibres (\lk{notation.23.3.5}{Notation\nobreakspace 23.3.5\null }).
\end{lemma}
\begin{proof}[prf:edict-collapse-fibres]
We prove by induction on the tuple $(\abs{\pi_0\Gen_{n-1}(P)},\ldots,\abs{\pi_0\Gen_1(P)})\in\N^{n-1}$ (\lk{section*.321}{Theorem\nobreakspace 3.4.7\null \nobreakspace\textup{{\textup  {(i)}}\null }}) in the lexicographic order that $(\operatorname{flat}_n)_*$ has $(-1)$-truncated fibres for every $P\in\Mol_n$ with $\#\Gen_n(P)=1$.
If $P=\At(\pi)$ is an $n$-atom (in particular, in the base case where the tuple is $(0,\ldots,0)$), then $(\operatorname{flat}_n)_*$ is $\id$ on $\Map_{\partial\Mol_n}(\pi,(c_{n-1},c_{n-1}))$ (\lk{theorem.3.3.3}{Theorem\nobreakspace 3.3.3\null }), whose fibres are contractible.
Otherwise, \lk{section*.2604}{Lemma\nobreakspace 23.1.10\null \nobreakspace\textup{{\textup  {(ii)}}\null }} gives $0\leq k\leq n-2$, $U\in\Mol_{n-1}\setminus(\walkingid^{n-1-k})^*\Mol_k$, and $P_1\in\Mol_n$ with $\#\Gen_n(P_1)=1$ such that $P\simeq P_2\circ_k P_1$ or $P\simeq P_1\circ_k P_2$, where $P_2=\walkingid^*U$.
Applying $\opd{k+1}$ (\lk{proposition.4.2.2}{Proposition\nobreakspace 4.2.2\null }\lk{section*.357}{\textup{{\textup  {(i)}}\null }}, \lk{section*.359}{\textup{{\textup  {(iii)}}\null }}), which exchanges the two factors of $\circ_k$ and fixes $\operatorname{flat}_n$, we may assume $P\simeq P_2\circ_k P_1$.
Then $P_1\inertto P$ is not an equivalence, so \lk{lemma.23.1.14}{Lemma\nobreakspace 23.1.14\null } strictly decreases the tuple $(\abs{\pi_0\Gen_{n-1}},\ldots,\abs{\pi_0\Gen_1})$.

The map $(\operatorname{flat}_n)_*\colon\Cut_k(c_n)\to\Cut_k(\walkingid^*c_{n-1})$ is a bijection.
The two factors of a $k$-cut of $\walkingid^*c_{n-1}$ have no $n$-generators (\lk{lemma.3.4.3}{Lemma\nobreakspace 3.4.3\null }, \lk{section*.184}{Lemma\nobreakspace 2.4.16\null \nobreakspace\textup{{\textup  {(i)}}\null }}).
Hence they are $\walkingid^*V_1$ and $\walkingid^*V_2$ with $V_2\circ_kV_1\simeq c_{n-1}$ (\lk{proposition.3.2.5}{Proposition\nobreakspace 3.2.5\null }, \lk{section*.67}{Proposition\nobreakspace 1.1.28\null \nobreakspace\textup{{\textup  {(iii)}}\null }\nobreakspace\textup{{\textup  {(e)}}\null }}), and one of them lies in $(\walkingid^{n-k})^*\Mol_k$ because $c_{n-1}$ is an $(n-1)$-atom (\lk{section*.2603}{Lemma\nobreakspace 23.1.10\null \nobreakspace\textup{{\textup  {(i)}}\null }}).
Since $k<n-1$ and $\operatorname{flat}_n$ is the mark of $\walkingid^*c_{n-1}$, \lk{lemma.23.1.11}{Lemma\nobreakspace 23.1.11\null } gives
\[
  \Cut_k(\walkingid^*c_{n-1})=\{\operatorname{flat}_n\circ r_{k,n}^+,\;\operatorname{flat}_n\circ r_{k,n}^-\},
\]
while $\Cut_k(c_n)=\{r_{k,n}^+,r_{k,n}^-\}$ (\lk{lemma.23.3.4}{Lemma\nobreakspace 23.3.4\null }).
We call the first (respectively second) cut summand of $\Map_{\Mol_n}(P,-)$ the part over the cut $r_{k,n}^+$ (respectively $r_{k,n}^-$) or its image.
Since $\Map_{\Mol_n}(P_2,c_n)=\varnothing$ (\lk{section*.278}{Theorem\nobreakspace 3.2.3\null \nobreakspace\textup{{\textup  {(iv)}}\null }}), only the first cut summand contributes to $\Map_{\Mol_n}(P,c_n)$.
Over every $g$ in the second cut summand of $\Map_{\Mol_n}(P,\walkingid^*c_{n-1})$, the fibre of $(\operatorname{flat}_n)_*$ is empty (hence $(-1)$-truncated).
Over every $g$ in the first cut summand, $(\operatorname{flat}_n)_*$ acts by $(\operatorname{flat}_n)_*$ on the $P_1$-factor and the identity on the $P_2$- and interface factors, so its fibre over $g$ is equivalent to the fibre of $(\operatorname{flat}_n)_*\colon\Map_{\Mol_n}(P_1,c_n)\to\Map_{\Mol_n}(P_1,\walkingid^*c_{n-1})$ over $g|_{P_1}$, which is $(-1)$-truncated by the induction hypothesis.
\end{proof}

\needspace{12\baselineskip}
\begin{lemma}[Whiskering squares are pullbacks]
\label{lem:edict-whiskering-pullbacks}
Let $n\geq2$ and $0\leq i<n-1$, with $A_1,A_2\in\Mol_n$ as in \lk{notation.23.3.5}{Notation\nobreakspace 23.3.5\null }.
For $r=1,2$, let $\operatorname{flat}_{n,r}\colon A_r\to\walkingid^*(c_{n-1}\circ_i c_{n-1})$ apply $\operatorname{flat}_n$ on the $c_n$-factor and the identity on the $\walkingid^*c_{n-1}$-factor, and let $\varpi_r\colon A_r\to c_n$ apply the unique active map $\walkingid^*c_{n-1}\to(\walkingid^{n-i})^*c_i$ (\lk{lemma.23.1.8}{Lemma\nobreakspace 23.1.8\null }) on the $\walkingid^*c_{n-1}$-factor and the identity on the $c_n$-factor.
\begin{enumerate}[label=\textup{(\roman*)}]
  \item\ilb{item:edict-whiskering-pullbacks-squares}
    The commutative squares
    \[
      \dg{199}{182.7399pt}{28.73265pt}{36.3pt}
      \qquad(r=1,2)
    \]
    are pullbacks in $\Catn{n}$ and hence in $\Mol_n\hookrightarrow(\Catn{n})_{c_n/}$.
  \item\ilb{item:edict-whiskering-pullbacks-composites}
    Along their common $(n-1)$-interface $c_{n-1}\circ_i c_{n-1}$, we have $A_2\circ_{n-1}A_1\simeq c_n\circ_i c_n\simeq A_1\circ_{n-1}A_2$.
\end{enumerate}
\end{lemma}
\begin{proof}[prf:edict-whiskering-pullbacks]
\emph{Assertion~\lk{section*.2651}{\textup{{\textup  {(i)}}\null }}.}
The four vertices are globular molecules (\lk{definition.5.3.10}{Definition\nobreakspace 5.3.10\null }), so they lie in $\Theta_n$ (\lk{proposition.5.3.13}{Proposition\nobreakspace 5.3.13\null }) and are compact gaunt strict $n$-categories (\lk{section*.50}{Proposition\nobreakspace 1.1.21\null \nobreakspace\textup{{\textup  {(i)}}\null }}).
By \lk{theorem.A.3.10}{Theorem\nobreakspace A.3.10\null }, the pullback in $\Catn{n}$ is $0$-truncated and can be computed as a strict pullback in $\Gaunt_n$.
Put $m=n-i$ and first compute for $r=1$.
By the globular-sum description in \lk{proposition.A.3.15}{Proposition\nobreakspace A.3.15\null }, the diagram for $r=1$ is the $i$-fold strict suspension of the corresponding diagram for $m$ and $i=0$, with pullback
\[
  W=c_m\times_{\walkingid^*c_{m-1}}\walkingid^*(c_{m-1}\circ_0 c_{m-1}).
\]
Indeed, at each outer suspension both strict functors preserve the two endpoints.
The pullback has those same endpoints, with forward hom the strict pullback of the forward homs, reverse hom empty, and endpoint endomorphism categories terminal.
Thus the original strict pullback is the $i$-fold strict suspension of $W$.

In $W$, the strict globe $c_m$ has forward hom $c_{m-1}$, and $\walkingid^*c_{m-1}$ has forward hom $\walkingid^*c_{m-2}$.
The two-step path object $\walkingid^*(c_{m-1}\circ_0 c_{m-1})$ has objects $0,1,2$ with adjacent homs $\walkingid^*c_{m-2}$ and long hom their product (\lk{proposition.A.3.15}{Proposition\nobreakspace A.3.15\null }).
The projection $p_{0,1}^{(m-1)}$ sends $0\mapsto0$ and $1,2\mapsto1$ and projects the long hom onto the first factor.
The pullback therefore has the three objects $(0,0),(1,1),(1,2)$, adjacent homs $c_{m-1}$ and $\walkingid^*c_{m-2}$ in that order, and long hom $c_{m-1}\times\walkingid^*c_{m-2}$ with concatenation composition.
These are the objects and homs of $\walkingid^*c_{m-1}\circ_0 c_m$, and its two displayed maps induce the identification with $W$.
After the $i$ strict suspensions this is the asserted square for $A_1$.
The maps under $c_n$ from a molecule $(T,t)$ to a molecule $(V,v)$ form the fibre of $t^*\colon\Map(T,V)\to\Map(c_n,V)$ over $v$, and fibres commute with pullbacks.
Hence the square is also a pullback in the full subcategory $\Mol_n\hookrightarrow(\Catn{n})_{c_n/}$ (\lk{definition.3.1.1}{Definition\nobreakspace 3.1.1\null }).
Applying the duality $\opd{i+1}$ (\lk{proposition.4.2.2}{Proposition\nobreakspace 4.2.2\null }), which exchanges $A_1$ with $A_2$ and $p_{i,1}^{(n-1)}$ with $p_{i,2}^{(n-1)}$ while fixing $\operatorname{flat}_n$, gives the case $r=2$.

\emph{Assertion~\lk{section*.2652}{\textup{{\textup  {(ii)}}\null }}.}
Interchange and unitality (\lk{lemma.23.1.9}{Lemma\nobreakspace 23.1.9\null }, \lk{lemma.1.1.33}{Lemma\nobreakspace 1.1.33\null }) give
\[
  A_2\circ_{n-1}A_1
  \simeq(c_n\circ_{n-1}\walkingid^*c_{n-1})\circ_i(\walkingid^*c_{n-1}\circ_{n-1}c_n)
  \simeq c_n\circ_i c_n
  \simeq(\walkingid^*c_{n-1}\circ_{n-1}c_n)\circ_i(c_n\circ_{n-1}\walkingid^*c_{n-1})
  \simeq A_1\circ_{n-1}A_2.
\]
\end{proof}

\begin{proposition}[Normalized autoequivalences fix binary composites of $c_n$]
\label{prop:edict-fix-binary-composites}
Let $n\geq2$, and let $\Phi\in\Aut(\Mol_n)$ satisfy $\Phi|_{\walkingid^*\Mol_{n-1}}\simeq\id_{\walkingid^*\Mol_{n-1}}$.
Then there exists $\varepsilon\in\{\id,\opd{n}\}$ such that, for every $0\leq i<n$, the composite $\varepsilon\circ\Phi$ fixes $c_n\circ_i c_n$ with its projections $p_{i,1},p_{i,2}$ (\lk{notation.23.3.5}{Notation\nobreakspace 23.3.5\null }).
\end{proposition}
\begin{proof}[prf:edict-fix-binary-composites]
By \lk{proposition.23.3.3}{Proposition\nobreakspace 23.3.3\null }, $\Phi$ fixes $c_n$ and $\mathsf b_n$ and preserves $\#\Gen_n$.
For every $0\leq i<n$, let $!\colon c_n\to c_n\circ_i c_n$ be the unique map.
Full faithfulness of $\Sigma^i$ (\lk{proposition.4.1.12}{Proposition\nobreakspace 4.1.12\null }, \lk{proposition.4.1.11}{Proposition\nobreakspace 4.1.11\null }) and $\Theta_{n-i}=\Delta\wr\Theta_{n-i-1}$ (\lk{section*.776}{Proposition\nobreakspace 7.3.15\null \nobreakspace\textup{{\textup  {(iii)}}\null }}, \lk{proposition.A.3.15}{Proposition\nobreakspace A.3.15\null }) give the three distinct endomorphisms
\[
  \operatorname{End}_{\Mol_n}(c_n\circ_i c_n)=\{\id,!\circ p_{i,1},!\circ p_{i,2}\}.
\]

\emph{Case $i=n-1$.}
Put $D=c_n\circ_{n-1}c_n$ and $X=\Phi(D)$, and let $Y\in\Mol_{n-1}$.
Restriction of functors $D\to Y$ to the first globe is an equivalence $\Map(D,Y)\simeq\Map(c_n,Y)$, because it is a base change of $(\sigma_{n-1}^-)^*\colon\Map(c_n,Y)\xrightarrow{\simeq}\Map(c_{n-1},Y)$ (\lk{lemma.1.1.32}{Lemma\nobreakspace 1.1.32\null }).
Its inverse is $p_{n-1,1}^*$.
Since $p_{n-1,1}\circ\nabla_{n-1,n}=\id_{c_n}$, restriction along the mark $\nabla_{n-1,n}$ of $D$ is an equivalence as well, so $\Map_{\Mol_n}(D,\walkingid^*Y)\simeq\ast$.
Applying $\Phi$, which fixes $c_n$ and $\walkingid^*Y$, we obtain $\#\Gen_n(X)=2$, $\Map_{\Mol_n}(X,\walkingid^*Y)\simeq\ast$ for every $Y\in\Mol_{n-1}$, $\Map_{\Mol_n}(X,c_n)\simeq S^0$ (\lk{lemma.23.3.4}{Lemma\nobreakspace 23.3.4\null }), and $\#\operatorname{End}_{\Mol_n}(X)=3$.
Write $X\simeq Q\circ_{n-1}P$ with $\#\Gen_n(P)=\#\Gen_n(Q)=1$ and interface $R\in\Mol_{n-1}$ (\lk{section*.2605}{Lemma\nobreakspace 23.1.10\null \nobreakspace\textup{{\textup  {(iii)}}\null }}), so $\Map_{\Mol_n}(X,c_n)=M_1\amalg M_2$ with
\begin{equations*}[rL]
  M_1&=\Map_{\Mol_n}(P,c_n)\mathop{\times}_{\Map_{\Mol_{n-1}}(R,c_{n-1})}\Map_{\Mol_n}(Q,\walkingid^*c_{n-1}),\\
  M_2&=\Map_{\Mol_n}(P,\walkingid^*c_{n-1})\mathop{\times}_{\Map_{\Mol_{n-1}}(R,c_{n-1})}\Map_{\Mol_n}(Q,c_n).
\end{equations*}
By \lk{lemma.23.3.6}{Lemma\nobreakspace 23.3.6\null }, $(\operatorname{flat}_n)_*\colon M_r\to\Map_{\Mol_n}(X,\walkingid^*c_{n-1})\simeq\ast$ has $(-1)$-truncated fibres, forcing $M_1\simeq\ast$ (with point $(f_P,g_Q)$) and $M_2\simeq\ast$ (with point $(g_P,f_Q)$).
Since $\Map_{\Mol_n}(X,\walkingid^*c_{n-1})\simeq\ast$, we have $\partial_{n-1}^+(f_P)\simeq\partial_{n-1}^-(f_Q)\colon R\to c_{n-1}$, gluing to $h=f_Q\circ_{n-1}f_P\colon X\to c_n\circ_{n-1}c_n$.
With the cut map $u_{(P,Q)}\colon c_n\circ_{n-1}c_n\to X$, we have $h\circ u_{(P,Q)}\simeq\id$.
The composite $u_{(P,Q)}\circ h\in\operatorname{End}_{\Mol_n}(X)$ induces a bijection on $\Map_{\Mol_n}(-,\mathsf b_n)$ (\lk{lemma.23.1.13}{Lemma\nobreakspace 23.1.13\null }), hence by the description of $\operatorname{End}_{\Mol_n}(X)$ it equals $\id_X$, giving $X\simeq c_n\circ_{n-1}c_n$.
The duality $\opd{n}$ fixes $\walkingid^*\Mol_{n-1}$ and swaps $p_{n-1,1}$ and $p_{n-1,2}$.
Replacing $\Phi$ by $\varepsilon\circ\Phi$ for a unique $\varepsilon\in\{\id,\opd{n}\}$ therefore fixes $c_n\circ_{n-1}c_n$ with its projections $p_{n-1,1},p_{n-1,2}$.

\emph{Case $0\leq i<n-1$.}
Put $X=\Phi(c_n\circ_i c_n)$, so that $\#\Gen_n(X)=2$.
Collapsing both factors defines a map $q\colon c_n\circ_i c_n\to\walkingid^*(c_{n-1}\circ_i c_{n-1})$ in $\Mol_n$ with
\[
  \operatorname{flat}_n\circ p_{i,r}\;\simeq\;\walkingid^*(p_{i,r}^{(n-1)})\circ q
  \qquad(r=1,2)
\]
(\lk{section*.67}{Proposition\nobreakspace 1.1.28\null \nobreakspace\textup{{\textup  {(iii)}}\null }\nobreakspace\textup{{\textup  {(e)}}\null }}).
For $Y\in\Mol_{n-1}$, precomposition with $q$ is an equivalence on functors into $Y$ (\lk{lemma.1.1.32}{Lemma\nobreakspace 1.1.32\null }), so it induces $\Map_{\Mol_n}(c_n\circ_i c_n,\walkingid^*Y)\simeq\Map_{\Mol_{n-1}}(c_{n-1}\circ_i c_{n-1},Y)$.
Since $\Phi$ is the identity on $\walkingid^*\Mol_{n-1}$ and fixes $\operatorname{flat}_n$, the unique map from the initial object $c_n$, two consequences follow for $\epsilon_X=\Phi(q)\colon X\to\walkingid^*(c_{n-1}\circ_i c_{n-1})$ and $h_r=\Phi(p_{i,r})\colon X\to c_n$.
First, $\epsilon_X$ induces $\Map_{\Mol_n}(X,\walkingid^*Y)\simeq\Map_{\Mol_{n-1}}(c_{n-1}\circ_i c_{n-1},Y)$ naturally in $Y\in\Mol_{n-1}$.
Second, $(\operatorname{flat}_n)_*$ identifies $\Map_{\Mol_n}(X,c_n)=\{h_1,h_2\}$ with $\{p_{i,1}^{(n-1)},p_{i,2}^{(n-1)}\}$.
Write $X\simeq Q\circ_{n-1}P$ with $\#\Gen_n(P)=\#\Gen_n(Q)=1$ (\lk{section*.2605}{Lemma\nobreakspace 23.1.10\null \nobreakspace\textup{{\textup  {(iii)}}\null }}), $\Map_{\Mol_n}(X,c_n)=M_1\amalg M_2$, and $\epsilon_X=(\epsilon_P,\epsilon_Q)$ matching at $\epsilon_R$.

Each of $M_1$ and $M_2$ contains exactly one of $h_1,h_2$, so $M_1\simeq\ast$ and $M_2\simeq\ast$.
To see this, let $z\colon c_n\to\mathsf b_n$ be the mark of $\mathsf b_n$.
The maps $z\circ p_{i,1}$ and $z\circ p_{i,2}$ detect different generators of $c_n\circ_i c_n$, so they are distinct (\lk{lemma.23.1.13}{Lemma\nobreakspace 23.1.13\null }), and hence so are $z\circ h_r\simeq\Phi(z\circ p_{i,r})$ for $r=1,2$.
If $h_1$ and $h_2$ both lay in $M_1$, then $z\circ h_1$ and $z\circ h_2$ would both send the generator of $Q$ to an identity, so both would detect the unique generator of $P$ and would be equivalent by \lk{lemma.23.1.13}{Lemma\nobreakspace 23.1.13\null }, a contradiction.
Exchanging $P$ and $Q$ excludes $h_1,h_2\in M_2$.

We lift $\epsilon_P\colon P\to\walkingid^*(c_{n-1}\circ_i c_{n-1})$ and $\epsilon_Q\colon Q\to\walkingid^*(c_{n-1}\circ_i c_{n-1})$ using \lk{lemma.23.3.7}{Lemma\nobreakspace 23.3.7\null }:
\begin{enumerate}[label=\textup{(\alph*)}]
  \item if $h_1\in M_1$ and $h_2\in M_2$, then \lk{section*.2651}{Lemma\nobreakspace 23.3.7\null \nobreakspace\textup{{\textup  {(i)}}\null }} lifts $(\epsilon_P,h_1|_P)$ to $\widetilde\epsilon_P\colon P\to A_1$ and $(\epsilon_Q,h_2|_Q)$ to $\widetilde\epsilon_Q\colon Q\to A_2$, gluing along $c_{n-1}\circ_i c_{n-1}$ to $H_X=\widetilde\epsilon_Q\circ_{n-1}\widetilde\epsilon_P\colon X\to A_2\circ_{n-1}A_1\simeq c_n\circ_i c_n$ (\lk{section*.2652}{Lemma\nobreakspace 23.3.7\null \nobreakspace\textup{{\textup  {(ii)}}\null }});
  \item if $h_2\in M_1$ and $h_1\in M_2$, then \lk{section*.2651}{Lemma\nobreakspace 23.3.7\null \nobreakspace\textup{{\textup  {(i)}}\null }} lifts $(\epsilon_P,h_2|_P)$ to $\widetilde\epsilon_P\colon P\to A_2$ and $(\epsilon_Q,h_1|_Q)$ to $\widetilde\epsilon_Q\colon Q\to A_1$, gluing to $H_X=\widetilde\epsilon_Q\circ_{n-1}\widetilde\epsilon_P\colon X\to A_1\circ_{n-1}A_2\simeq c_n\circ_i c_n$ (\lk{section*.2652}{Lemma\nobreakspace 23.3.7\null \nobreakspace\textup{{\textup  {(ii)}}\null }}).
\end{enumerate}
In both cases, $p_{i,r}\circ H_X\simeq h_r=\Phi(p_{i,r})$ for $r=1,2$.
Applying the same construction to $\Phi^{-1}$ gives $H_Y\colon\Phi^{-1}(c_n\circ_i c_n)\to c_n\circ_i c_n$ with $p_{i,r}\circ H_Y\simeq\Phi^{-1}(p_{i,r})$.
Then $H_X\circ\Phi(H_Y)\in\operatorname{End}_{\Mol_n}(c_n\circ_i c_n)$ commutes with both $p_{i,r}$, forcing $H_X\circ\Phi(H_Y)\simeq\id_{c_n\circ_i c_n}$.
Likewise $H_Y\circ\Phi^{-1}(H_X)\in\operatorname{End}_{\Mol_n}(c_n\circ_i c_n)$ commutes with both $p_{i,r}$, forcing $H_Y\circ\Phi^{-1}(H_X)\simeq\id_{c_n\circ_i c_n}$ and hence $\Phi(H_Y)\circ H_X\simeq\id_{\Phi(c_n\circ_i c_n)}$.
Thus $H_X\colon\Phi(c_n\circ_i c_n)\xrightarrow{\simeq}c_n\circ_i c_n$ satisfies $p_{i,r}\circ H_X\simeq\Phi(p_{i,r})$ for $r=1,2$.
\end{proof}

\begin{hypothesis}[Normalized autoequivalence]
\label{hyp:edict-normalized}
Let $n\geq2$, and let $\Phi\in\Aut(\Mol_n)$ satisfy $\Phi|_{\walkingid^*\Mol_{n-1}}\simeq\id_{\walkingid^*\Mol_{n-1}}$ and fix $c_n\circ_i c_n$ with its projections $p_{i,1},p_{i,2}$ (\lk{notation.23.3.5}{Notation\nobreakspace 23.3.5\null }) for every $0\leq i<n$.
\end{hypothesis}

\begin{lemma}[Normalized autoequivalences on composable pairs]
\label{lem:edict-induced-on-pairs}
Assume \lk{hypothesis.23.3.9}{Hypothesis\nobreakspace 23.3.9\null }, let $0\leq i<n$, and let $\widetilde\Phi_i\in\Aut(\cD_i)$ be as in \lk{notation.23.3.5}{Notation\nobreakspace 23.3.5\null }.
Then there are natural equivalences
\[
  \circ_i\circ\widetilde\Phi_i\;\simeq\;\Phi\circ\circ_i
  \qquad\text{and}\qquad
  \widetilde\Phi_i\circ\operatorname{whisk}_r\;\simeq\;\operatorname{whisk}_r\circ\Phi
  \quad(r=1,2).
\]
\end{lemma}
\begin{proof}[prf:edict-induced-on-pairs]
Under $\cD_i\simeq(\Mol_n)_{(c_n\circ_i c_n)/}$, the functor $\circ_i$ is the target projection (\lk{lemma.23.2.5}{Lemma\nobreakspace 23.2.5\null }, \lk{section*.277}{Theorem\nobreakspace 3.2.3\null \nobreakspace\textup{{\textup  {(iii)}}\null }}), which proves the first equivalence.

For $W\in\Mol_n$ with mark $w\colon c_n\to W$, the composite $w\circ p_{i,r}\colon c_n\circ_i c_n\to c_n\to W$ restricts to $w$ on the $r$th globe and to $w\circ\sigma_i^\pm\circ\walkingid^{n-i}$ on the other, with the sign $+$ for $r=1$ and $-$ for $r=2$ (\lk{lemma.23.3.4}{Lemma\nobreakspace 23.3.4\null }).
Hence the corresponding pair has the entries $W$ and $(\walkingid^{n-i})^*\partial_i^\pm W$ of $\operatorname{whisk}_r(W)$ (\lk{lemma.3.1.3}{Lemma\nobreakspace 3.1.3\null }, \lk{section*.278}{Theorem\nobreakspace 3.2.3\null \nobreakspace\textup{{\textup  {(iv)}}\null }}).
On the pairs whose other entry lies in $(\walkingid^{n-i})^*\Mol_i$, the projection to the $r$th entry is an equivalence, because it is a base change of the equivalence $\partial_i^\mp\colon(\walkingid^{n-i})^*\Mol_i\to\Mol_i$.
Thus $\operatorname{whisk}_r$ is the functor $W\mapsto(w\circ p_{i,r})$.
Since $\Phi$ fixes $c_n\circ_i c_n$, $c_n$, and $p_{i,r}$, it carries $w\circ p_{i,r}$ to $\Phi(w)\circ p_{i,r}$, which proves the second equivalence.
\end{proof}

\begin{lemma}[Automorphisms of a right adjoint with fully faithful left adjoint]
\label{lem:edict-right-adjoint-centre}
Let $L\dashv R$ be an adjunction with $L\colon\cD\hookrightarrow\cC$ fully faithful.
Then $R^*\colon\Fun(\cD,\cD)\to\Fun(\cC,\cD)$ is fully faithful, and $\Aut_{\Fun(\cC,\cD)}(R)\simeq Z(\cD)$.
\end{lemma}
\begin{proof}[prf:edict-right-adjoint-centre]
The left adjoint $R^{\op}\colon\cC^{\op}\to\cD^{\op}$ has fully faithful right adjoint $L^{\op}$ and hence is a localization.
By \cite[{Definition~6.3.1.9, \href{https://kerodon.net/tag/01MP}{Tag\nobreakspace 01MP}}]{Lur18}, \cite[{Proposition~6.3.3.3, \href{https://kerodon.net/tag/04JH}{Tag\nobreakspace 04JH}}]{Lur18}, and \cite[{Proposition~6.3.3.7, \href{https://kerodon.net/tag/04JL}{Tag\nobreakspace 04JL}}]{Lur18}, precomposition with $R^{\op}$ is fully faithful; taking opposites gives full faithfulness of $R^*$.
Applying $R^*$ to $\id_{\cD}$ gives $\Aut_{\Fun(\cC,\cD)}(R)\simeq\Aut_{\Fun(\cD,\cD)}(\id_{\cD})=Z(\cD)$ (\lk{notation.23.1.2}{Notation\nobreakspace 23.1.2\null }).
\end{proof}

\begin{lemma}[The centre of $\partial\Mol_m$ is contractible]
\label{lem:edict-boundary-centre}
For every $m\geq1$, $Z(\partial\Mol_m)\simeq\ast$ (\lk{notation.23.1.2}{Notation\nobreakspace 23.1.2\null }).
\end{lemma}
\begin{proof}[prf:edict-boundary-centre]
We induct on $m\geq1$.
For $m=1$, $\partial\Mol_1\simeq\Mol_0\times\Mol_0\simeq\ast$ (\lk{section*.276}{Theorem\nobreakspace 3.2.3\null \nobreakspace\textup{{\textup  {(ii)}}\null }}, \lk{lemma.3.1.18}{Lemma\nobreakspace 3.1.18\null }), so $Z(\partial\Mol_1)\simeq\ast$.
Let $m\geq2$, and assume $Z(\partial\Mol_{m-1})\simeq\ast$.
By \lk{section*.276}{Theorem\nobreakspace 3.2.3\null \nobreakspace\textup{{\textup  {(ii)}}\null }}, $\partial\Mol_m\simeq\Mol_{m-1}\times_{\partial\Mol_{m-1}}\Mol_{m-1}$ with projections $\pr_1,\pr_2\colon\partial\Mol_m\to\Mol_{m-1}$ and common boundary $\partial_{\partial}\colon\partial\Mol_m\to\partial\Mol_{m-1}$.
Taking automorphisms of $\id_{\partial\Mol_m}$ in $\Fun(\partial\Mol_m,\partial\Mol_m)$ yields the pullback
\[
  Z(\partial\Mol_m)\;\simeq\;
  \Aut_{\Fun(\partial\Mol_m,\Mol_{m-1})}(\pr_1)
  \mathop{\times}_{\Aut_{\Fun(\partial\Mol_m,\partial\Mol_{m-1})}(\partial_{\partial})}
  \Aut_{\Fun(\partial\Mol_m,\Mol_{m-1})}(\pr_2).
\]
By \lk{lemma.23.3.2}{Lemma\nobreakspace 23.3.2\null } and \lk{lemma.23.3.11}{Lemma\nobreakspace 23.3.11\null } applied to $\operatorname{pad}^-\dashv\pr_1$, $\operatorname{pad}^+\dashv\pr_2$, and $\operatorname{pad}^0\dashv\partial_{\partial}$, the three spaces identify with $Z(\Mol_{m-1})$, $Z(\partial\Mol_{m-1})$, and $Z(\Mol_{m-1})$.
The outer terms are contractible by \lk{theorem.23.2.10}{Theorem\nobreakspace 23.2.10\null } and the base term is contractible by the induction hypothesis, so $Z(\partial\Mol_m)\simeq\ast$.
\end{proof}

For $\Phi\in\Aut(\Mol_n)$ preserving the essential image $\At(\partial\Mol_n)\hookrightarrow\Mol_n$, write $\Phi_\partial=\partial\circ\Phi\circ\At\in\Aut(\partial\Mol_n)$ for the induced autoequivalence (\lk{theorem.3.3.3}{Theorem\nobreakspace 3.3.3\null }).

\begin{proposition}[Normalized autoequivalences fix atoms and boundaries]
\label{prop:edict-fix-profiles}
Assume \lk{hypothesis.23.3.9}{Hypothesis\nobreakspace 23.3.9\null }.
\begin{enumerate}[label=\textup{(\roman*)}]
  \item\ilb{item:edict-fix-profiles-atoms}
    $\Phi$ preserves the full subcategory $\At(\partial\Mol_n)\hookrightarrow\Mol_n$.
  \item\ilb{item:edict-fix-profiles-boundary}
    The induced autoequivalence $\Phi_{\partial}\in\Aut(\partial\Mol_n)$ satisfies $\Phi_{\partial}\simeq\id_{\partial\Mol_n}$.
  \item\ilb{item:edict-fix-profiles-commutation}
    $\Phi\circ\At\simeq\At$ and $\partial\circ\Phi\simeq\partial$ naturally.
\end{enumerate}
\end{proposition}
\begin{proof}[prf:edict-fix-profiles]
By \lk{lemma.23.1.12}{Lemma\nobreakspace 23.1.12\null } and \lk{proposition.23.3.3}{Proposition\nobreakspace 23.3.3\null }, $\Phi$ preserves $\At(\partial\Mol_n)$, proving~\lk{section*.2658}{\textup{{\textup  {(i)}}\null }}.
Let $\Phi_{\partial}=\partial\circ\Phi\circ\At\in\Aut(\partial\Mol_n)$.
By full faithfulness of $\At\dashv\partial$ (\lk{theorem.3.3.3}{Theorem\nobreakspace 3.3.3\null }), $\Phi\circ\At\simeq\At\circ\Phi_{\partial}$ and $\partial\circ\Phi\simeq\Phi_{\partial}\circ\partial$, and since $\Phi|_{\walkingid^*\Mol_{n-1}}\simeq\id$, we have $\Phi_{\partial}\circ\diag\simeq\diag$.
Moreover, $\widetilde\Phi_{n-1}\in\Aut(\cD_{n-1})$ satisfies $\widetilde\Phi_{n-1}(\operatorname{whisk}_r(W))\simeq\operatorname{whisk}_r(\Phi(W))$ for $r=1,2$ (\lk{lemma.23.3.10}{Lemma\nobreakspace 23.3.10\null }).
Note also that $\Phi'=\opd{n}\circ\Phi\circ\opd{n}$ again satisfies \lk{hypothesis.23.3.9}{Hypothesis\nobreakspace 23.3.9\null } (since $\opd{n}$ fixes $\walkingid^*\Mol_{n-1}$ pointwise and fixes or swaps the projections of each $c_n\circ_i c_n$), and satisfies $\Phi'_{\partial}\simeq\operatorname{sw}\circ\Phi_{\partial}\circ\operatorname{sw}$, where $\operatorname{sw}(X_-,X_+)=(X_+,X_-)$ on $\partial\Mol_n$ (\lk{proposition.4.2.2}{Proposition\nobreakspace 4.2.2\null }).

\emph{Step~1: $\Phi_{\partial}$ fixes $(\mathsf b_{n-1},\tau_{n-1})$ and $(\tau_{n-1},\mathsf b_{n-1})$.}
The full subcategory
\[
  \mathcal U=\bigl\{(X_-,X_+)\in\partial\Mol_n:\Map_{\partial\Mol_n}\bigl(\diag(\mathsf b_{n-1}),(X_-,X_+)\bigr)\neq\varnothing\bigr\}\hookrightarrow\partial\Mol_n
\]
is preserved by $\Phi_{\partial}$.
For $\sigma\in\partial\Mol_{n-1}$, write $\Mol_{n-1}^\sigma=\fib_\sigma(\partial\colon\Mol_{n-1}\to\partial\Mol_{n-1})$ and $\partial\Mol_n(\sigma)=\fib_\sigma(\partial_{\partial}\colon\partial\Mol_n\to\partial\Mol_{n-1})\simeq\Mol_{n-1}^\sigma\times\Mol_{n-1}^\sigma$.
By $\At\dashv\partial$, we have $\mathcal U=\partial\Mol_n(\partial\tau_{n-1})\simeq\Mol_{n-1}^{\partial\tau_{n-1}}\times\Mol_{n-1}^{\partial\tau_{n-1}}$.
In $\Mol_{n-1}^{\partial\tau_{n-1}}$, $\Gen_{n-1}(X)=\varnothing$ implies $X\simeq\tau_{n-1}$ (\lk{lemma.23.1.8}{Lemma\nobreakspace 23.1.8\null }), so every $(X_-,X_+)\in\mathcal U\setminus\{(\tau_{n-1},\tau_{n-1})\}$ maps into $\mathcal K_-=\Mol_{n-1}^{\partial\tau_{n-1}}\times\{\tau_{n-1}\}$ or $\mathcal K_+=\{\tau_{n-1}\}\times\Mol_{n-1}^{\partial\tau_{n-1}}$ (\lk{lemma.23.1.13}{Lemma\nobreakspace 23.1.13\null }).
Thus $\mathcal K_-,\mathcal K_+$ are the only two minimal cosieves of $\mathcal U$ strictly containing $\{(\tau_{n-1},\tau_{n-1})\}$, with initial objects $(\mathsf b_{n-1},\tau_{n-1})$ and $(\tau_{n-1},\mathsf b_{n-1})$, so $\Phi_{\partial}$ fixes both or swaps them.

Suppose for contradiction that $\Phi_{\partial}$ swaps them.
Set $B_0=\mathsf b_{n-1}$, $Y=\At(\tau_{n-1},B_0)$, $P=\At(\tau_{n-1},B_0\circ_0 B_0)$, $Q=\At(B_0\circ_0 B_0,B_0)$, and $X=Q\circ_{n-1}P$.
Then $\Map_{\cD_{n-1}}((P,Q),\operatorname{whisk}_1(Y))\simeq\Map_{\Mol_{n-1}}(B_0\circ_0 B_0,B_0)$ has cardinality~$2$ (\lk{lemma.23.1.13}{Lemma\nobreakspace 23.1.13\null }).
Under the swap, $W=\Phi(Y)\simeq\At(B_0,\tau_{n-1})$ has $\operatorname{whisk}_1(W)=(W,\tau_n)$, while $(P',Q')=\widetilde\Phi_{n-1}(P,Q)$ satisfies
\[
  \#\Gen_n(P')
  =\#\Map_{\cD_{n-1}}\bigl((P',Q'),\operatorname{whisk}_1(\mathsf b_n)\bigr)
  =\#\Map_{\cD_{n-1}}\bigl((P,Q),\operatorname{whisk}_1(\mathsf b_n)\bigr)=1
\]
(\lk{lemma.23.1.13}{Lemma\nobreakspace 23.1.13\null }) and $\partial_{n-1}^-P'=\partial_{n-1}^-\Phi(X)=\pr_1(\Phi_{\partial}(\partial X))=\pr_1(\Phi_{\partial}(\tau_{n-1},B_0))=B_0$.
Repeatedly splitting off nontrivial identity factors $\walkingid^*U$ along directions $0\leq k\leq n-2$ from $P'$ (\lk{section*.2604}{Lemma\nobreakspace 23.1.10\null \nobreakspace\textup{{\textup  {(ii)}}\null }}, strictly decreasing the tuple $(\abs{\pi_0\Gen_{n-1}},\ldots,\abs{\pi_0\Gen_1})\in\N^{n-1}$ in the lexicographic order at each step by \lk{lemma.23.1.14}{Lemma\nobreakspace 23.1.14\null }) terminates at an $n$-atom $A_{P'}$.
At each step $P_0\simeq\walkingid^*U\circ_k P_1$ (or $P_1\circ_k\walkingid^*U$), a map $P_0\to W$ lifts along the left fibration $\circ_k$ to a map from the pair of factors to a $k$-cut of $W$ (\lk{section*.277}{Theorem\nobreakspace 3.2.3\null \nobreakspace\textup{{\textup  {(iii)}}\null }}).
The factor of this cut that receives $\walkingid^*U$ lies in the cosieve $\walkingid^*\Mol_{n-1}$ (\lk{section*.278}{Theorem\nobreakspace 3.2.3\null \nobreakspace\textup{{\textup  {(iv)}}\null }}).
Since $W$ is an $n$-atom with $\partial_k^\pm W\simeq\tau_k$, the cut has factors $\tau_n$ and $W$ and lies in a contractible component of $\Cut_k(W)$ (\lk{section*.2603}{Lemma\nobreakspace 23.1.10\null \nobreakspace\textup{{\textup  {(i)}}\null }}, \lk{lemma.23.1.11}{Lemma\nobreakspace 23.1.11\null }).
Because $\tau_n$ and $\tau_k$ are terminal, restriction to $P_1$ is an equivalence $\Map_{\Mol_n}(P_0,W)\xrightarrow{\simeq}\Map_{\Mol_n}(P_1,W)$.
Moreover, since $k\leq n-2$, the face formula \lk{section*.312}{Lemma\nobreakspace 3.4.1\null \nobreakspace\textup{{\textup  {(iii)}}\null }\nobreakspace\textup{{\textup  {(a)}}\null }} gives $\partial_{n-1}^-P_0\simeq U\circ_k\partial_{n-1}^-P_1$ when $P_0\simeq\walkingid^*U\circ_k P_1$, or $\partial_{n-1}^-P_0\simeq\partial_{n-1}^-P_1\circ_k U$ when $P_0\simeq P_1\circ_k\walkingid^*U$, so $\Gen_{n-1}(\partial_{n-1}^-P_1)$ is a disjoint summand of $\Gen_{n-1}(\partial_{n-1}^-P_0)$ (\lk{lemma.2.1.7}{Lemma\nobreakspace 2.1.7\null }).
Iterating gives $\Map_{\Mol_n}(P',W)\xrightarrow{\simeq}\Map_{\Mol_n}(A_{P'},W)$ and $\#\Gen_{n-1}(\partial_{n-1}^-A_{P'})\leq\#\Gen_{n-1}(\partial_{n-1}^-P')=\#\Gen_{n-1}(B_0)=1$.
On the other hand, $\At\dashv\partial$ (\lk{theorem.3.3.3}{Theorem\nobreakspace 3.3.3\null }) and \lk{lemma.23.1.13}{Lemma\nobreakspace 23.1.13\null } give
\[
  \Map_{\cD_{n-1}}\bigl((P',Q'),\operatorname{whisk}_1(W)\bigr)
  \simeq\Map_{\Mol_n}(P',W)
  \simeq\Map_{\Mol_n}(A_{P'},W)
  \simeq\Gen_{n-1}(\partial_{n-1}^-A_{P'}),
\]
whence
\begin{equations*}[rL]
  2&=\;\#\Map_{\cD_{n-1}}\bigl((P,Q),\operatorname{whisk}_1(Y)\bigr)
  \;=\;\#\Map_{\cD_{n-1}}\bigl((P',Q'),\operatorname{whisk}_1(W)\bigr)\\
  &=\;\#\Gen_{n-1}(\partial_{n-1}^-A_{P'})
  \;\leq\;\#\Gen_{n-1}(B_0)=1,
\end{equations*}
a contradiction.
Hence $\Phi_{\partial}$ fixes $(\mathsf b_{n-1},\tau_{n-1})$ and $(\tau_{n-1},\mathsf b_{n-1})$.

\emph{Step~2: Case $n=2$.}
Here $\partial\Mol_2=\Mol_1\times\Mol_1$, and $\mathcal K_-,\mathcal K_+$ are the essential images of the fully faithful right adjoints $R_1(X)=(X,\tau_1)$ of $\pr_1$ and $R_2(X)=(\tau_1,X)$ of $\pr_2$.
Since $\Phi_{\partial}$ preserves $\mathcal K_-$ and $\mathcal K_+$, it induces autoequivalences $\alpha_r=\pr_r\circ\Phi_{\partial}\circ R_r\in\Aut(\Mol_1)$ ($r=1,2$) with $\Phi_{\partial}\circ R_r\simeq R_r\circ\alpha_r$.
Passing to left adjoints gives $\pr_r\circ\Phi_{\partial}\simeq\alpha_r\circ\pr_r$, so $\Phi_{\partial}\simeq\alpha_1\times\alpha_2$.
Since $\Phi_{\partial}\circ\diag\simeq\diag$, we obtain $\alpha_1\simeq\alpha_2\simeq\id_{\Mol_1}$ and hence $\Phi_{\partial}\simeq\id_{\partial\Mol_2}$.

\emph{Step~3: Case $n\geq3$.}
By \lk{lemma.23.1.13}{Lemma\nobreakspace 23.1.13\null }, $\Phi_{\partial}$ preserves $\#\Gen_{n-1}$ on each coordinate.
Since $\operatorname{pad}^0\dashv\partial_{\partial}$ (\lk{lemma.23.3.2}{Lemma\nobreakspace 23.3.2\null }) and $\operatorname{pad}^0(\sigma)=\diag(\At(\sigma))$ lies in $\diag(\Mol_{n-1})$, we have $\partial_{\partial}\circ\Phi_{\partial}\simeq\partial_{\partial}$ naturally, so $\Phi_{\partial}$ preserves each fibre $\partial\Mol_n(\sigma)\simeq\Mol_{n-1}^\sigma\times\Mol_{n-1}^\sigma$.

We claim that $\Phi_{\partial}$ preserves $\operatorname{pad}^\epsilon(\Mol_{n-1})$ for both $\epsilon\in\{-,+\}$.
Fix $B\in\Mol_{n-1}$ with $\sigma=\partial B$, and write $(B',C')=\Phi_{\partial}(\operatorname{pad}^-(B))$.
Then $\#\Gen_{n-1}(C')=\#\Gen_{n-1}(\At(\sigma))=1$.
Let $q_B\colon\operatorname{pad}^-(B)\to\diag(B)$ correspond to $\id_B$ under $\operatorname{pad}^-\dashv\pr_1$ (\lk{lemma.23.3.2}{Lemma\nobreakspace 23.3.2\null }), and choose an equivalence $a\colon\Phi_{\partial}\circ\diag\simeq\diag$.
Since $\partial_{\partial}(q_B)$ is an equivalence and $\partial_{\partial}\circ\Phi_{\partial}\simeq\partial_{\partial}$, the map $\partial_{\partial}(a_B\circ\Phi_{\partial}(q_B))$ identifies the common boundary of $B'$ and $C'$ with $\sigma$, so that $(B',C')\in\Mol_{n-1}^\sigma\times\Mol_{n-1}^\sigma$.
For $f\colon B\to Y$ in $\Mol_{n-1}$, we have $a_Y\circ\Phi_{\partial}(\diag(f)\circ q_B)\simeq\diag(f)\circ a_B\circ\Phi_{\partial}(q_B)$, and the boundary of this map is $\partial f$.
Hence $\Phi_{\partial}$ and $a$ yield, naturally in $Y\in\Mol_{n-1}$ over $\Map_{\partial\Mol_{n-1}}(\sigma,\partial Y)$,
\begin{equation}\label{eq:edict-profile-probe}
  \Map_{\Mol_{n-1}}(B',Y)\mathop{\times}_{\Map_{\partial\Mol_{n-1}}(\sigma,\partial Y)}\Map_{\Mol_{n-1}}(C',Y)
  \;\simeq\;
  \Map_{\Mol_{n-1}}(B,Y),
\end{equation}
and $\id_B$ corresponds to maps $i_1\colon B'\to B$ and $i_2\colon C'\to B$ in $\Mol_{n-1}^\sigma$.
\begin{enumerate}[label=\textup{(\alph*)}]
  \item \emph{Subclaim~A:} For both $\epsilon\in\{-,+\}$, if $B$ has no nontrivial identity factor ($B\not\simeq\walkingid^*V\circ_k B_1$ and $B\not\simeq B_1\circ_k\walkingid^*V$ for $0\leq k\leq n-3$, $V\notin(\walkingid^{n-2-k})^*\Mol_k$), then $\Phi_{\partial}(\operatorname{pad}^\epsilon(B))\simeq\operatorname{pad}^\epsilon(B)$ in $\partial\Mol_n(\sigma)$.
  We prove $\epsilon=-$; the case $\epsilon=+$ follows by applying the $\epsilon=-$ case to $\Phi'=\opd{n}\circ\Phi\circ\opd{n}$, which conjugates $\Phi_{\partial}$ by $\operatorname{sw}$ and exchanges $\operatorname{pad}^-$ with $\operatorname{pad}^+$.
  If $C'\not\simeq\At(\sigma)$, then \lk{section*.2604}{Lemma\nobreakspace 23.1.10\null \nobreakspace\textup{{\textup  {(ii)}}\null }} gives $0\leq k\leq n-3$, $U\notin(\walkingid^{n-2-k})^*\Mol_k$, and $C'_1$ such that $C'\simeq\walkingid^*U\circ_k C'_1$ or $C'\simeq C'_1\circ_k\walkingid^*U$.
  Lifting $i_2$ along $\circ_k$ (\lk{section*.277}{Theorem\nobreakspace 3.2.3\null \nobreakspace\textup{{\textup  {(iii)}}\null }}) gives $B\simeq\walkingid^*V\circ_k B_1$ (respectively, $B\simeq B_1\circ_k\walkingid^*V$).
  Applying $\partial_{n-2}^+$ yields a morphism $(\partial_{n-2}^+C'_1,U)\to(\partial_{n-2}^+B_1,V)$ (respectively, $(U,\partial_{n-2}^+C'_1)\to(V,\partial_{n-2}^+B_1)$) over the equivalence $\partial_{n-2}^+(i_2)$ in the left fibration $\circ_k$, which is conservative (\cite[{Proposition~4.4.2.11, \href{https://kerodon.net/tag/019K}{Tag\nobreakspace 019K}}]{Lur18}), forcing $V\simeq U\notin(\walkingid^{n-2-k})^*\Mol_k$, a contradiction.
  Thus $C'\simeq\At(\sigma)$, and $\At\dashv\partial$ identifies the second factor of \lk{equation.23.1}{Equation\nobreakspace 23.1\null } with the base $\Map_{\partial\Mol_{n-1}}(\sigma,\partial Y)$.
  Hence precomposition with $i_1$ is an equivalence $\Map_{\Mol_{n-1}}(B,Y)\simeq\Map_{\Mol_{n-1}}(B',Y)$ for every $Y$, and $i_1\colon B'\to B$ is an equivalence in $\Mol_{n-1}^\sigma$ by the Yoneda lemma.
  \item \emph{Subclaim~B:} For arbitrary $B\in\Mol_{n-1}$, $C'\simeq\At(\sigma)$.
  Otherwise write $C'\simeq\walkingid^*U\circ_k C'_1$ or $C'\simeq C'_1\circ_k\walkingid^*U$ ($0\leq k\leq n-3$, $U\notin(\walkingid^{n-2-k})^*\Mol_k$) by \lk{section*.2604}{Lemma\nobreakspace 23.1.10\null \nobreakspace\textup{{\textup  {(ii)}}\null }}, and set $D_k=c_{n-1}\circ_k c_{n-1}$ with $\rho_k=\partial D_k$.
  For every splitting $D_k\simeq\walkingid^*V\circ_r E$ or $D_k\simeq E\circ_r\walkingid^*V$ ($0\leq r\leq n-3$), both top generators of $D_k$ come from $E$, so their atomic supports $c_{n-1}\inertto D_k$ factor through $E\inertto D_k$ (\lk{section*.102}{Lemma\nobreakspace 1.3.5\null \nobreakspace\textup{{\textup  {(ii)}}\null }}).
  Hence on $\pi_0\Gen_s$ ($r<s\leq n-2$), the surjection $\pi_0\Gen_s(c_{n-1})^{\amalg2}\twoheadrightarrow\pi_0\Gen_s(D_k)\cong\pi_0\Gen_s(V)\amalg\pi_0\Gen_s(E)$ forces $\Gen_s(V)=\varnothing$ and $V\in(\walkingid^{n-2-r})^*\Mol_r$ (\lk{lemma.23.1.8}{Lemma\nobreakspace 23.1.8\null }).
  Thus $D_k$ satisfies Subclaim~A, so Subclaim~A for $\epsilon=+$ gives $\Phi_{\partial}(\operatorname{pad}^+(D_k))\simeq\operatorname{pad}^+(D_k)$.
  Collapsing the first coordinate via $\At\dashv\partial$ and applying \lk{lemma.23.1.12}{Lemma\nobreakspace 23.1.12\null } then yields
  \begin{equations*}[rL]
    \Cut_k(C')
    &\;\simeq\;\Map_{\partial\Mol_n}\bigl(\operatorname{pad}^+(D_k),(B',C')\bigr)
    \;\simeq\;\Map_{\partial\Mol_n}\bigl(\operatorname{pad}^+(D_k),(B,\At(\sigma))\bigr)\\
    &\;\simeq\;\Cut_k(\At(\sigma))\;\simeq\;S^0,
  \end{equations*}
  contradicting the nontrivial cut of $C'$ in direction~$k$.
\end{enumerate}

By Subclaim~B, $\Phi_{\partial}\circ\operatorname{pad}^-\simeq\operatorname{pad}^-\circ\alpha_1$ for some $\alpha_1\in\Aut(\Mol_{n-1})$; substituting into \lk{equation.23.1}{Equation\nobreakspace 23.1\null } gives $\alpha_1\simeq\id_{\Mol_{n-1}}$ by Yoneda, so $\pr_1\circ\Phi_{\partial}\simeq\pr_1$ (by passing to right adjoints in \lk{lemma.23.3.2}{Lemma\nobreakspace 23.3.2\null }).
Applying the same result to $\Phi'=\opd{n}\circ\Phi\circ\opd{n}$ gives $\pr_2\circ\Phi_{\partial}\simeq\pr_2$.
By \lk{lemma.23.3.2}{Lemma\nobreakspace 23.3.2\null }, \lk{lemma.23.3.11}{Lemma\nobreakspace 23.3.11\null }, and \lk{lemma.23.3.12}{Lemma\nobreakspace 23.3.12\null }, we have $\Aut_{\Fun(\partial\Mol_n,\partial\Mol_{n-1})}(\partial_{\partial})\simeq Z(\partial\Mol_{n-1})\simeq\ast$, gluing $\pr_1\circ\Phi_{\partial}\simeq\pr_1$ and $\pr_2\circ\Phi_{\partial}\simeq\pr_2$ to $\Phi_{\partial}\simeq\id_{\partial\Mol_n}$.
This proves~\lk{section*.2659}{\textup{{\textup  {(ii)}}\null }}, and~\lk{section*.2660}{\textup{{\textup  {(iii)}}\null }} follows from $\Phi\circ\At\simeq\At\circ\Phi_{\partial}$ and $\partial\circ\Phi\simeq\Phi_{\partial}\circ\partial$.
\end{proof}

\begin{construction}[The $i$-collapse]
\label{con:edict-collapse}
Let $0\leq i\leq n$ and $C\in\Free_n$, and let $\eta_{C_{\leq i}}\colon C_{\leq i}\to\abs{C_{\leq i}}$ be the groupoid-completion unit (\lk{notation.1.1.31}{Notation\nobreakspace 1.1.31\null }).
The \emph{$i$-collapse} of $C$ is the pushout
\[
  \operatorname{Coll}_i(C)=C\mathop{\amalg}_{C_{\leq i}}\abs{C_{\leq i}}
\]
in $\Catn{n}$, with the cobase change $\kappa_C\colon C\to\operatorname{Coll}_i(C)$ of $\eta_{C_{\leq i}}$.
\end{construction}

\begin{lemma}[The $i$-collapse is free and kills generators of dimensions $1,\ldots,i$]
\label{lem:edict-universal-collapse}
Let $0\leq i\leq n$ (\lk{construction.23.3.14}{Construction\nobreakspace 23.3.14\null }).
\begin{enumerate}[label=\textup{(\roman*)}]
  \item\ilb{item:edict-universal-collapse-generators-lower}
    For every $C\in\Free_n$, $\operatorname{Coll}_i(C)\in\Free_n$, the map $\kappa_C\colon C\to\operatorname{Coll}_i(C)$ is active, and
    \begin{equations*}[c]
      \Gen_0\bigl(\operatorname{Coll}_i(C)\bigr)\simeq\abs{C_{\leq i}},\qquad
      \Gen_r\bigl(\operatorname{Coll}_i(C)\bigr)=\varnothing\quad(1\leq r\leq i),\\
      \Gen_k\bigl(\operatorname{Coll}_i(C)\bigr)\simeq\Gen_k(C)\quad(i<k\leq n).
    \end{equations*}
  \item\ilb{item:edict-universal-collapse-preserves-inert-colimits}
    If $r\colon C\inertto D$ is inert in $\Free_n$, then $\operatorname{Coll}_i(r)\colon\operatorname{Coll}_i(C)\inertto\operatorname{Coll}_i(D)$ is inert in $\Free_n$.
    Moreover, the resulting endofunctor $\operatorname{Coll}_i\colon(\Free_n)^{\Inert}\to(\Free_n)^{\Inert}$ preserves all small colimits.
\end{enumerate}
\end{lemma}
\begin{proof}[prf:edict-universal-collapse]
Write $C=\Free(K)$; then $C_{\leq i}\simeq\Free(K_{\leq i})\in\Free_i$ (\lk{corollary.2.3.24}{Corollary\nobreakspace 2.3.24\null }, \lk{corollary.2.6.9}{Corollary\nobreakspace 2.6.9\null }), and $K_{\leq i}\to K$ in $\Cpd_n$ is a monomorphism on every generator space with complement $\Gen_k(K)$ in dimensions $i<k\leq n$.
The unit $\eta_{C_{\leq i}}\colon C_{\leq i}\to\abs{C_{\leq i}}$ is active in $\Catn{i}$ (\lk{section*.105}{Proposition\nobreakspace 1.3.6\null \nobreakspace\textup{{\textup  {(ii)}}\null }}), hence in $\Catn{n}$, because $\Catn{i}\hookrightarrow\Catn{n}$ preserves small colimits and maps the generating units and walking compositions of dimension at most~$i$ (\lk{definition.1.2.11}{Definition\nobreakspace 1.2.11\null }) to generators (\lk{lemma.1.1.29}{Lemma\nobreakspace 1.1.29\null }\lk{section*.70}{\textup{{\textup  {(i)}}\null }}--\lk{section*.71}{\textup{{\textup  {(ii)}}\null }}, \lk{section*.83}{Proposition\nobreakspace 1.2.15\null \nobreakspace\textup{{\textup  {(i)}}\null }}).
Applying \lk{proposition.2.8.4}{Proposition\nobreakspace 2.8.4\null } to $K_{\leq i}\to K$ and $\eta_{C_{\leq i}}\colon C_{\leq i}\actto\abs{C_{\leq i}}\in\Spa\hookrightarrow\Free_n$ yields $\operatorname{Coll}_i(C)\in\Free_n$, activity of $\kappa_C$, and the asserted generator spaces, proving~\lk{section*.2662}{\textup{{\textup  {(i)}}\null }}.

For $r\colon\Free(K)\inertto\Free(K')$ inert, $\abs{r_{\leq i}}\in\Spa=\Cpd_0$ is inert (\lk{section*.104}{Proposition\nobreakspace 1.3.6\null \nobreakspace\textup{{\textup  {(i)}}\null }}), and successive applications of \lk{theorem.2.3.25}{Theorem\nobreakspace 2.3.25\null } for dimensions $i+1,\ldots,n$ show that $\operatorname{Coll}_i(r)$ is inert.
The functors $(-)_{\leq i}\colon\Cpd_n\to\Cpd_i$, $\Free\colon\Cpd_n\to\Catn{n}$ (\lk{lemma.2.1.7}{Lemma\nobreakspace 2.1.7\null }), and $\abs{-}\colon\Catn{i}\to\Spa\hookrightarrow\Catn{n}$ (\lk{notation.1.1.31}{Notation\nobreakspace 1.1.31\null }) all preserve small colimits.
For a diagram indexed by $J$, both orders of taking colimits compute the colimit over $J\times(\bullet\leftarrow\bullet\to\bullet)$.
Hence the composite $\Cpd_n\xrightarrow{\Free}(\Free_n)^{\Inert}\xrightarrow{\operatorname{Coll}_i}(\Free_n)^{\Inert}\hookrightarrow\Catn{n}$ preserves all small colimits.
Since $\Free\colon\Cpd_n\to\Catn{n}$ preserves small colimits and is conservative (\lk{lemma.2.6.1}{Lemma\nobreakspace 2.6.1\null }), $\operatorname{Coll}_i$ preserves all small colimits on $(\Free_n)^{\Inert}\simeq\Cpd_n$ (\lk{theorem.2.6.2}{Theorem\nobreakspace 2.6.2\null }), proving~\lk{section*.2663}{\textup{{\textup  {(ii)}}\null }}.
\end{proof}

\begin{construction}[The $i$-collapse on categories of molecules]
\label{con:edict-collapse-molecules}
Let $0\leq i\leq n$ and $D\in\Free_n$.
Since $\operatorname{Coll}_i(E)\in\Free_n$ and $\kappa_E\colon E\actto\operatorname{Coll}_i(E)$ is active (\lk{section*.2662}{Lemma\nobreakspace 23.3.15\null \nobreakspace\textup{{\textup  {(i)}}\null }}), the composite $\kappa_E\circ a$ is active (\lk{section*.84}{Proposition\nobreakspace 1.2.15\null \nobreakspace\textup{{\textup  {(ii)}}\null }}) for every $(E,a)\in\Mol(D)$.
Define $\operatorname{Coll}_i\colon\Mol(D)\to\Mol(D)$ by $\operatorname{Coll}_i(E,a)=(\operatorname{Coll}_i(E),\kappa_E\circ a)$, with the natural transformation $\kappa\colon\id_{\Mol(D)}\Rightarrow\operatorname{Coll}_i$.
\end{construction}

\begin{corollary}[The $i$-collapse commutes with faces, identities, and compositions]
\label{cor:edict-collapse-faces}
Let $0\leq i\leq n$ (\lk{construction.23.3.16}{Construction\nobreakspace 23.3.16\null }).
\begin{enumerate}[label=\textup{(\roman*)}]
  \item\ilb{item:edict-collapse-faces-operations}
    $\operatorname{Coll}_i$ and $\kappa$ commute with all faces $\partial_r^\epsilon$ ($0\leq r<n$), with $\walkingid^*$ ($i<n$), and with every binary composition $\circ_k$ ($0\leq k<n$).
  \item\ilb{item:edict-collapse-faces-trivial}
    If $i<n$, then $\partial_i^\epsilon(\operatorname{Coll}_i(X))\simeq\tau_i$ for every $X\in\Mol_n$ and $\epsilon\in\{-,+\}$.
\end{enumerate}
\end{corollary}
\begin{proof}[prf:edict-collapse-faces]
\emph{Step~1: for every $g\colon D'\to D$ in $\Free_n$, $\operatorname{Coll}_i\circ g^!\simeq g^!\circ\operatorname{Coll}_i$, intertwining $\kappa_{g^!(-)}$ with $g^!(\kappa)$.}
Let $g\colon D'\to D$ in $\Free_n$ and $(E,a)\in\Mol(D)$, and let $a\circ g\simeq r\circ a'$ with $a'\colon D'\actto S$ active and $r\colon S\inertto E$ inert, so that $g^!(E,a)=(S,a')$.
Naturality of $\kappa$ on $r$ gives $\operatorname{Coll}_i(r)\circ\kappa_S\circ a'\simeq\kappa_E\circ a\circ g$, and $\operatorname{Coll}_i(r)$ is inert by \lk{section*.2663}{Lemma\nobreakspace 23.3.15\null \nobreakspace\textup{{\textup  {(ii)}}\null }}.
Hence, by \lk{lemma.3.1.3}{Lemma\nobreakspace 3.1.3\null }, $\operatorname{Coll}_i(g^!(E,a))\simeq g^!(\operatorname{Coll}_i(E,a))$ and $g^!(\kappa_E)\simeq\kappa_S$.

\emph{Step~2: the assertions.}
Specializing $g$ in Step~1 to $\sigma_r^\epsilon$, $\walkingid$, and $\mathrm{in}_1,\mathrm{in}_2,\nabla_{k,n}\colon c_n\to c_n\amalg_{c_k}c_n$ (\lk{section*.277}{Theorem\nobreakspace 3.2.3\null \nobreakspace\textup{{\textup  {(iii)}}\null }}) yields~\lk{section*.2665}{\textup{{\textup  {(i)}}\null }}.
For $i<n$ and $R\in\Mol_i$, we have $\operatorname{Coll}_i(R)=\abs{R}\simeq c_0$ (\lk{section*.326}{Proposition\nobreakspace 3.5.1\null \nobreakspace\textup{{\textup  {(ii)}}\null }}), so~\lk{section*.2665}{\textup{{\textup  {(i)}}\null }} gives $\partial_i^\epsilon(\operatorname{Coll}_i(X))\simeq\operatorname{Coll}_i(\partial_i^\epsilon X)\simeq\tau_i$, proving~\lk{section*.2666}{\textup{{\textup  {(ii)}}\null }}.
\end{proof}

\begin{lemma}[A one-generator molecule whose collapse factors through an atom is an atom]
\label{lem:edict-collapse-factorization-atom}
Let $1\leq i<k\leq n$, and let $X\in\Mol_k$ satisfy $\#\Gen_k(X)=1$ with $\partial_i^+X$ an $i$-atom.
Suppose that $\kappa_X\colon X\to\operatorname{Coll}_i(X)$ (\lk{construction.23.3.16}{Construction\nobreakspace 23.3.16\null }) factors as $X\xrightarrow{u}W\xrightarrow{v}\operatorname{Coll}_i(X)$ through a $k$-atom $W\in\Mol_k$ with $\partial_i^+W\simeq\mathsf b_i$.
Then $X$ is a $k$-atom.
\end{lemma}
\begin{proof}[prf:edict-collapse-factorization-atom]
Suppose for contradiction that $X$ is not a $k$-atom.
By \lk{section*.2604}{Lemma\nobreakspace 23.1.10\null \nobreakspace\textup{{\textup  {(ii)}}\null }}, $X\simeq\walkingid^*U\circ_r X_1$ or $X\simeq X_1\circ_r\walkingid^*U$ with $0\leq r\leq k-2$, $U\in\Mol_{k-1}\setminus(\walkingid^{k-1-r})^*\Mol_r$, and $\#\Gen_k(X_1)=1$.
We write the argument for $X\simeq\walkingid^*U\circ_r X_1$; in the reverse order $X\simeq X_1\circ_r\walkingid^*U$, the two entries of every cut pair below are swapped with the same conclusion.
Put $d=\dimeff(U)\in\{r+1,\ldots,k-1\}$ (\lk{lemma.23.1.8}{Lemma\nobreakspace 23.1.8\null }).
\begin{enumerate}[label=\textup{(\alph*)}]
  \item \emph{Case $r<d\leq i$.}
  Since $d=\dimeff(U)\leq i$, \lk{lemma.23.1.8}{Lemma\nobreakspace 23.1.8\null } gives $\walkingid^*U\simeq(\walkingid^{k-i})^*U_i$ with $U_i\in\Mol_i$ and $\dimeff(U_i)=d>r$, so $\partial_i^+(\walkingid^*U)\simeq U_i\notin(\walkingid^{i-r})^*\Mol_r$ (\lk{section*.309}{Lemma\nobreakspace 3.4.1\null \nobreakspace\textup{{\textup  {(i)}}\null }}).
  Because $r<i$ and $\partial_i^+X\simeq\partial_i^+(\walkingid^*U)\circ_r\partial_i^+X_1$ is an $i$-atom, \lk{section*.2603}{Lemma\nobreakspace 23.1.10\null \nobreakspace\textup{{\textup  {(i)}}\null }} forces $\partial_i^+X_1\in(\walkingid^{i-r})^*\Mol_r$, and in particular $\partial_i^+X_1\in\walkingid^*\Mol_{i-1}$.
  Since $\circ_r$ is a left fibration (\lk{section*.277}{Theorem\nobreakspace 3.2.3\null \nobreakspace\textup{{\textup  {(iii)}}\null }}), $u\colon X\to W$ lifts to a morphism $(X_1,\walkingid^*U)\to(W_1,W_2)$ in $\cD_r$ over $u$.
  Because $W$ is a $k$-atom, one of $W_1,W_2$ lies in $(\walkingid^{k-r})^*\Mol_r$ and the other is $W$ (\lk{section*.2603}{Lemma\nobreakspace 23.1.10\null \nobreakspace\textup{{\textup  {(i)}}\null }}); since $\walkingid^*\Mol_{k-1}$ is a cosieve (\lk{section*.278}{Theorem\nobreakspace 3.2.3\null \nobreakspace\textup{{\textup  {(iv)}}\null }}) and $W\notin\walkingid^*\Mol_{k-1}$, we have $W_1\simeq W$, giving a morphism $u_1\colon X_1\to W$.
  Applying $\partial_i^+$ then maps $\partial_i^+X_1\in\walkingid^*\Mol_{i-1}$ to the $i$-atom $\mathsf b_i$, contradicting cosieve closure of $\walkingid^*\Mol_{i-1}$.
  \item \emph{Case $d>i$.}
  Lifting $X\xrightarrow{u}W\xrightarrow{v}\operatorname{Coll}_i(X)$ along $\circ_r$ starting at $(X_1,\walkingid^*U)$ sends $\walkingid^*U$ into the cosieve $(\walkingid^{k-r})^*\Mol_r$, so its image $C$ in $\operatorname{Coll}_i(X)$ satisfies $\Gen_d(C)=\varnothing$.
  Yet \lk{section*.2665}{Corollary\nobreakspace 23.3.17\null \nobreakspace\textup{{\textup  {(i)}}\null }} lifts $\kappa_X$ to $(\kappa_{X_1},\walkingid^*\kappa_U)$, so uniqueness of lifts in a left fibration gives $C\simeq\walkingid^*\operatorname{Coll}_i(U)$, forcing $\varnothing=\Gen_d(C)\simeq\Gen_d(\operatorname{Coll}_i(U))\simeq\Gen_d(U)\neq\varnothing$ (\lk{section*.2662}{Lemma\nobreakspace 23.3.15\null \nobreakspace\textup{{\textup  {(i)}}\null }}), a contradiction.
\end{enumerate}
Hence $X$ is a $k$-atom.
\end{proof}

\begin{lemma}[The image of $\Lambda^\mp_{i,n}$ is detected by maps to $i$-trivial molecules]
\label{lem:edict-lambda-characterization}
Let $n\geq2$, $1\leq i<n$, $\epsilon\in\{-,+\}$ with opposite sign $\bar\epsilon$, and $Q'\in\Mol_n$, and let $\Lambda^\epsilon_{i,n}$ be as in \lk{construction.23.3.1}{Construction\nobreakspace 23.3.1\null }.
Suppose:
\begin{enumerate}[label=\textup{(\roman*)}]
  \item\ilb{item:edict-lambda-characterization-terminal-mapping-property-elementary-extension}
    $\Map_{\Mol_n}(Q',W)\simeq\ast$ for every $W\in\Mol_n$ with $\partial_i^\epsilon W\simeq\tau_i$;
  \item\ilb{item:edict-lambda-characterization-positive-boundary-atomic}
    $\partial_i^{\bar\epsilon}Q'$ is an $i$-atom.
\end{enumerate}
Then $Q'\simeq\Lambda^\epsilon_{i,n}(\partial_i^\epsilon Q')$.
\end{lemma}
\begin{proof}[prf:edict-lambda-characterization]
We first reduce $\epsilon=+$ to $\epsilon=-$.
By \lk{lemma.4.2.3}{Lemma\nobreakspace 4.2.3\null } and \lk{section*.359}{Proposition\nobreakspace 4.2.2\null \nobreakspace\textup{{\textup  {(iii)}}\null }}, the involution $\opd{i+1}$ acts as the identity on $\Mol_i$, exchanges $\partial_i^-$ with $\partial_i^+$ on $\Mol_{i+1}$ (hence exchanges $\operatorname{pad}^-$ with $\operatorname{pad}^+$), commutes with $\partial_k^\pm$ for all $k>i$, and commutes with $\At$ and $\operatorname{pad}^0$; hence $(\Lambda^-_{i,n}(R))^{\opd{i+1}}\simeq\Lambda^+_{i,n}(R)$ for every $R\in\Mol_i$.
If $Q'$ satisfies~\lk{section*.2669}{\textup{{\textup  {(i)}}\null }}--\lk{section*.2670}{\textup{{\textup  {(ii)}}\null }} for $\epsilon=+$, then $(Q')^{\opd{i+1}}$ satisfies~\lk{section*.2669}{\textup{{\textup  {(i)}}\null }}--\lk{section*.2670}{\textup{{\textup  {(ii)}}\null }} for $\epsilon=-$, so the $\epsilon=-$ case yields $(Q')^{\opd{i+1}}\simeq\Lambda^-_{i,n}(\partial_i^-(Q')^{\opd{i+1}})\simeq\Lambda^-_{i,n}(\partial_i^+Q')$ and applying $\opd{i+1}$ gives $Q'\simeq\Lambda^+_{i,n}(\partial_i^+Q')$.

Assume now that $\epsilon=-$.
We prove $Q'\simeq\Lambda^-_{i,n}(\partial_i^-Q')$ by induction on $m=n-i\geq1$; put $R'=\partial_i^-Q'$.

\emph{Step~1: $Q'$ is an $n$-atom.}
Testing~\lk{section*.2669}{\textup{{\textup  {(i)}}\null }} at $W=\mathsf b_n$ gives $\#\Gen_n(Q')=1$ (\lk{lemma.23.1.13}{Lemma\nobreakspace 23.1.13\null }).
Set $W_0=\Lambda^-_{i,n}(\tau_i)$, an $n$-atom with $\partial_i^-W_0\simeq\tau_i$ and $\partial_i^+W_0\simeq\mathsf b_i$.
Put $Y=\operatorname{Coll}_i(Q')$, so that $\partial_i^-Y\simeq\tau_i$ (\lk{section*.2666}{Corollary\nobreakspace 23.3.17\null \nobreakspace\textup{{\textup  {(ii)}}\null }}).
Since $\Lambda^-_{i,n}\dashv\partial_i^-$ (\lk{lemma.23.3.2}{Lemma\nobreakspace 23.3.2\null }) and $\tau_i$ is terminal,
\[
  \Map_{\Mol_n}(W_0,Y)\;\simeq\;\Map_{\Mol_i}(\tau_i,\partial_i^-Y)\;\simeq\;\ast.
\]
Let $v\colon W_0\to Y$ be the map given by this equivalence, and let $u\colon Q'\to W_0$ be the map given by~\lk{section*.2669}{\textup{{\textup  {(i)}}\null }}.
Since $\Map_{\Mol_n}(Q',Y)\simeq\ast$ by~\lk{section*.2669}{\textup{{\textup  {(i)}}\null }}, $\kappa_{Q'}\simeq v\circ u\colon Q'\to W_0\to\operatorname{Coll}_i(Q')$.
By \lk{lemma.23.3.18}{Lemma\nobreakspace 23.3.18\null }, $Q'$ is an $n$-atom, so $Q'\simeq\At(S'_-,S'_+)$ with $S'_\pm=\partial_{n-1}^\pm Q'$.

\emph{Step~2: $Q'\simeq\Lambda^-_{i,n}(R')$.}
For $m=1$ ($i=n-1$), $S'_-=R'$ and $S'_+$ is an $(n-1)$-atom with $\partial S'_+\simeq\partial R'$, so $S'_+\simeq\At(\partial R')$ and $Q'\simeq\Lambda^-_{n-1,n}(R')$.
For $m\geq2$ ($1\leq i\leq n-2$), testing~\lk{section*.2669}{\textup{{\textup  {(i)}}\null }} at $W=\walkingid^*\mathsf b_{n-1}$ via $\At\dashv\partial$ (\lk{theorem.3.3.3}{Theorem\nobreakspace 3.3.3\null }) gives
\[
  \ast\simeq\Map_{\Mol_n}\bigl(\At(S'_-,S'_+),\walkingid^*\mathsf b_{n-1}\bigr)
  \simeq\Gen_{n-1}(S'_-)\times\Gen_{n-1}(S'_+),
\]
forcing $\#\Gen_{n-1}(S'_-)=\#\Gen_{n-1}(S'_+)=1$.
Here $W_0=\At(A_0,A_0)$ with $A_0=\Lambda^-_{i,n-1}(\tau_i)$ an $(n-1)$-atom satisfying $\partial_i^+A_0\simeq\mathsf b_i$, while $\partial_i^+S'_\delta\simeq\partial_i^+Q'$ is an $i$-atom for $\delta\in\{-,+\}$.
Applying $\partial_{n-1}^\delta$ to $\kappa_{Q'}\simeq v\circ u$ yields $\kappa_{S'_\delta}\simeq v_\delta\circ u_\delta\colon S'_\delta\to A_0\to\operatorname{Coll}_i(S'_\delta)$ (\lk{section*.2665}{Corollary\nobreakspace 23.3.17\null \nobreakspace\textup{{\textup  {(i)}}\null }}).
Applying \lk{lemma.23.3.18}{Lemma\nobreakspace 23.3.18\null } in dimension $k=n-1$ shows that $S'_-$ and $S'_+$ are both $(n-1)$-atoms with common boundary $\sigma$, giving $S'_-\simeq S'_+\simeq S'=\At(\sigma)$.
For every $T\in\Mol_{n-1}$ with $\partial_i^-T\simeq\tau_i$, full faithfulness of $\At\dashv\partial$ collapses
\[
  \ast\simeq\Map_{\Mol_n}(Q',\walkingid^*T)
  \simeq\Map_{\Mol_{n-1}}(S',T)\mathop{\times}_{\Map_{\partial\Mol_{n-1}}(\partial S',\partial T)}\Map_{\Mol_{n-1}}(S',T)
  \simeq\Map_{\Mol_{n-1}}(S',T).
\]
By induction on $m$, $S'\simeq\Lambda^-_{i,n-1}(R')$, whence $Q'\simeq\At(S',S')\simeq\Lambda^-_{i,n}(R')$.
\end{proof}

Under \lk{hypothesis.23.3.9}{Hypothesis\nobreakspace 23.3.9\null }, \lk{section*.2660}{Proposition\nobreakspace 23.3.13\null \nobreakspace\textup{{\textup  {(iii)}}\null }} gives $\partial_i^\pm\circ\Phi\simeq\partial_i^\pm$ for every $0\leq i<n$, so $\Phi\times_{\id_{\Mol_i}}\Phi\in\Aut(\cD_i)$ is defined (\lk{notation.7.1.14}{Notation\nobreakspace 7.1.14\null }).

\begin{proposition}[Normalized autoequivalences commute with compositions]
\label{prop:edict-commute-compositions}
Assume \lk{hypothesis.23.3.9}{Hypothesis\nobreakspace 23.3.9\null }, and let $0\leq i<n$.
Then $\widetilde\Phi_i\simeq\Phi\times_{\id_{\Mol_i}}\Phi$ in $\Aut(\cD_i)$ (\lk{notation.23.3.5}{Notation\nobreakspace 23.3.5\null }).
\end{proposition}
\begin{proof}[prf:edict-commute-compositions]
Set $\Psi=(\Phi^{-1}\times_{\id_{\Mol_i}}\Phi^{-1})\circ\widetilde\Phi_i\in\Aut(\cD_i)$.
Then $\Psi\circ\operatorname{whisk}_r\simeq\operatorname{whisk}_r$ for $r=1,2$ (\lk{lemma.23.3.10}{Lemma\nobreakspace 23.3.10\null }).

The autoequivalence $\Psi$ also fixes the exterior $i$-faces $\partial_i^-\circ\pr_1$ and $\partial_i^+\circ\pr_2$.
Since $\partial_i^\pm\circ\Phi\simeq\partial_i^\pm$ (\lk{section*.2660}{Proposition\nobreakspace 23.3.13\null \nobreakspace\textup{{\textup  {(iii)}}\null }}) and $\partial_i^+\circ\pr_2\simeq\partial_i^+\circ(\circ_i)$ (\lk{section*.313}{Lemma\nobreakspace 3.4.1\null \nobreakspace\textup{{\textup  {(iii)}}\null }\nobreakspace\textup{{\textup  {(b)}}\null }}), \lk{lemma.23.3.10}{Lemma\nobreakspace 23.3.10\null } gives
\[
  \partial_i^+\pr_2\Psi
  \simeq\partial_i^+\pr_2\widetilde\Phi_i
  \simeq\partial_i^+(\circ_i)\widetilde\Phi_i
  \simeq\partial_i^+\Phi(\circ_i)
  \simeq\partial_i^+(\circ_i)
  \simeq\partial_i^+\pr_2,
\]
and $\partial_i^-\pr_1\Psi\simeq\partial_i^-\pr_1$ follows in the same way.

\emph{Case $i=0$.}
Here $\cD_0=\Mol_n\times\Mol_n$ (\lk{lemma.3.1.18}{Lemma\nobreakspace 3.1.18\null }) with $(P,Q)=\operatorname{whisk}_1(P)\times\operatorname{whisk}_2(Q)$; since $\Psi$ preserves products and fixes $\operatorname{whisk}_1,\operatorname{whisk}_2$, we have $\Psi\simeq\id_{\cD_0}$.

\emph{Case $1\leq i<n$.}
Write $\operatorname{int}_i=\partial_i^+\circ\pr_1\simeq\partial_i^-\circ\pr_2\colon\cD_i\to\Mol_i$ for the interface projection.
By \lk{lemma.23.3.2}{Lemma\nobreakspace 23.3.2\null }, the functors $\pr_1,\pr_2\colon\cD_i\to\Mol_n$ and $\operatorname{int}_i\colon\cD_i\to\Mol_i$ admit fully faithful left adjoints:
\begin{equations*}[rL]
  L_1\colon\Mol_n\hookrightarrow\cD_i, &\qquad L_1(P)=\bigl(P,\Lambda^-_{i,n}(\partial_i^+P)\bigr),\\
  L_2\colon\Mol_n\hookrightarrow\cD_i, &\qquad L_2(Q)=\bigl(\Lambda^+_{i,n}(\partial_i^-Q),Q\bigr),\\
  L_0\colon\Mol_i\hookrightarrow\cD_i, &\qquad L_0(R)=\bigl(\Lambda^+_{i,n}(R),\Lambda^-_{i,n}(R)\bigr).
\end{equations*}
Fix $P\in\Mol_n$ with $R=\partial_i^+P$, and put $(P',Q')=\Psi(L_1(P))$ with $R'=\partial_i^+P'=\partial_i^-Q'$.
Since $\Psi|_{\operatorname{whisk}_r(\Mol_n)}\simeq\id$ and $\Lambda^-_{i,n}\dashv\partial_i^-$, for every $W\in\Mol_n$ we have
\begin{equations}[rL]
  \Map_{\Mol_n}(P',W)\mathop{\times}_{\Map_{\Mol_i}(R',\partial_i^+W)}\Map_{\Mol_n}\bigl(Q',(\walkingid^{n-i})^*\partial_i^+W\bigr) &\;\simeq\;\Map_{\Mol_n}(P,W), \label{eq:edict-comp-test-1}\\
  \Map_{\Mol_n}\bigl(P',(\walkingid^{n-i})^*\partial_i^-W\bigr)\mathop{\times}_{\Map_{\Mol_i}(R',\partial_i^-W)}\Map_{\Mol_n}(Q',W) &\;\simeq\;\Map_{\Mol_n}\bigl(P,(\walkingid^{n-i})^*\partial_i^-W\bigr). \label{eq:edict-comp-test-2}
\end{equations}
Whenever $\partial_i^-W\simeq\tau_i$, \lk{equation.23.3}{Equation\nobreakspace 23.3\null } collapses to $\Map_{\Mol_n}(Q',W)\simeq\ast$; moreover, $\partial_i^+Q'\simeq\partial_i^+\pr_2L_1(P)=\partial_i^+\Lambda^-_{i,n}(R)\simeq\At(\partial R)$ is an $i$-atom (\lk{construction.23.3.1}{Construction\nobreakspace 23.3.1\null }).
By the $\epsilon=-$ case of \lk{lemma.23.3.19}{Lemma\nobreakspace 23.3.19\null }, $Q'$ lies in the essential image of $\Lambda^-_{i,n}$, so the counit $\Lambda^-_{i,n}(R')\to Q'$ is an equivalence.
Hence the second factor of \lk{equation.23.2}{Equation\nobreakspace 23.2\null } maps to the base by an equivalence, and projection to the first factor yields
\[
  \Map_{\Mol_n}\bigl(\pr_1(\Psi(L_1(P))),W\bigr)\;\simeq\;\Map_{\Mol_n}(P,W)
  \qquad\text{naturally in }P,W,
\]
so $\pr_1\circ\Psi\circ L_1\simeq\id_{\Mol_n}$ by full faithfulness of the covariant Yoneda embedding $\Mol_n^{\op}\to\Fun(\Mol_n,\Spa)$.
The counit $L_1(P')\to(P',Q')$ of $L_1\dashv\pr_1$ is an equivalence, because its second entry is the counit $\Lambda^-_{i,n}(R')\to Q'$.
Hence $\Psi\circ L_1\simeq L_1\circ\pr_1\circ\Psi\circ L_1\simeq L_1$.
Passing to right adjoints gives $\pr_1\circ\Psi\simeq\pr_1$.

In the same way, fixing $Q\in\Mol_n$ and putting $(P'',Q'')=\Psi(L_2(Q))$ with $R''=\partial_i^+P''=\partial_i^-Q''$, testing against $\operatorname{whisk}_1(W)$ with $\partial_i^+W\simeq\tau_i$ gives $\Map_{\Mol_n}(P'',W)\simeq\ast$, while $\partial_i^-P''\simeq\partial_i^-\Lambda^+_{i,n}(\partial_i^-Q)\simeq\At(\partial\partial_i^-Q)$ is an $i$-atom.
The $\epsilon=+$ case of \lk{lemma.23.3.19}{Lemma\nobreakspace 23.3.19\null } gives $P''\simeq\Lambda^+_{i,n}(R'')$; testing against $\operatorname{whisk}_2(W)$ then yields $\pr_2\circ\Psi\circ L_2\simeq\id_{\Mol_n}$, hence $\Psi\circ L_2\simeq L_2$ and $\pr_2\circ\Psi\simeq\pr_2$.

The equivalences $\pr_1\circ\Psi\simeq\pr_1$ and $\pr_2\circ\Psi\simeq\pr_2$ induce two equivalences $\operatorname{int}_i\circ\Psi\simeq\operatorname{int}_i$, and a homotopy between these glues them to $\Psi\simeq\id_{\cD_i}$.
Such a homotopy exists, because $L_0$ is a fully faithful left adjoint of $\operatorname{int}_i$ and hence $\Aut_{\Fun(\cD_i,\Mol_i)}(\operatorname{int}_i)\simeq Z(\Mol_i)\simeq\ast$ (\lk{lemma.23.3.11}{Lemma\nobreakspace 23.3.11\null }, \lk{theorem.23.2.10}{Theorem\nobreakspace 23.2.10\null }).
\end{proof}

\begin{lemma}[Autoequivalences of $\Theta_d^{\Act}$ fixing objects, projections, and composition are trivial]
\label{lem:edict-theta-active-automorphisms}
Let $d\geq1$, and let $\Psi\in\Aut(\Theta_d^{\Act})$ satisfy:
\begin{enumerate}[label=\textup{(\roman*)}]
  \item\ilb{item:edict-theta-active-automorphisms-objects}
    $\Psi(T)=T$ for every $T\in\Theta_d$;
  \item\ilb{item:edict-theta-active-automorphisms-projections}
    $\Psi(p_{i,r})=p_{i,r}$ for every $0\leq i<d$ and $r\in\{1,2\}$ (\lk{notation.23.3.5}{Notation\nobreakspace 23.3.5\null }, with $p_{0,1},p_{0,2}\colon[2]\to[1]$ the two maps in $\Delta^{\Act}$ when $d=1$);
  \item\ilb{item:edict-theta-active-automorphisms-composition}
    when $d\geq2$, $\Psi(g\circ_i f)=\Psi(g)\circ_i\Psi(f)$ for every $0\leq i<d$ and every $i$-composable pair of active morphisms $f,g$ in $\Theta_d^{\Act}$.
\end{enumerate}
Then $\Psi=\id_{\Theta_d^{\Act}}$.
\end{lemma}
\begin{proof}[prf:edict-theta-active-automorphisms]
We induct on $d\geq1$.
For $d=1$, $\Theta_1^{\Act}=\Delta^{\Act}$.
The set $\Hom_{\Delta^{\Act}}([m],[1])=\{a_1<\cdots<a_m\}$ carries the intrinsic order in which $a_r\leq a_s$ if and only if there exists $h\colon[m]\to[2]$ in $\Delta^{\Act}$ with $p_{0,1}\circ h=a_r$ and $p_{0,2}\circ h=a_s$.
By~\lk{section*.2674}{\textup{{\textup  {(ii)}}\null }}, $\Psi$ preserves this order and therefore fixes $\Hom_{\Delta^{\Act}}([m],[1])$ pointwise.
Because $[1]$ is a coseparator in $\Delta^{\Act}\simeq\Delta_+^{\op}$, this forces $\Psi=\id_{\Theta_1^{\Act}}$.

Now let $d\geq2$ and assume the claim in dimension $d-1$.
Suspension $\Sigma\colon\Theta_{d-1}^{\Act}\hookrightarrow\Theta_d^{\Act}$ is fully faithful (\lk{proposition.4.1.12}{Proposition\nobreakspace 4.1.12\null }) and preserved by $\Psi$ (\lk{proposition.4.1.11}{Proposition\nobreakspace 4.1.11\null }), so $\Psi|_{\Sigma(\Theta_{d-1}^{\Act})}=\id$ by the induction hypothesis.
Let $f\colon T_1\actto T_0$ be a morphism in $\Theta_d^{\Act}$ with $T_1,T_0\neq\tau_d$.
Write $T_1=\Sigma(A_k)\circ_0\cdots\circ_0\Sigma(A_1)$ and $T_0=\Sigma(B_m)\circ_0\cdots\circ_0\Sigma(B_1)$ (\lk{proposition.A.3.15}{Proposition\nobreakspace A.3.15\null }, \lk{section*.483}{Lemma\nobreakspace 5.3.8\null \nobreakspace\textup{{\textup  {(i)}}\null }}).
When $k=1$, $f$ is determined by its step projections $\varpi_r\circ f\colon\Sigma(A_1)\actto\Sigma(B_r)$ (\lk{section*.946}{Lemma\nobreakspace 8.6.5\null \nobreakspace\textup{{\textup  {(iii)}}\null }}), each fixed by~\lk{section*.2675}{\textup{{\textup  {(iii)}}\null }} and $\Psi|_{\Sigma(\Theta_{d-1}^{\Act})}=\id$, so $\Psi(f)=f$.
For general $k\geq1$, $f$ decomposes via $\circ_0$ into a $k$-fold $0$-cut $T_0=W_k\circ_0\cdots\circ_0 W_1$ and morphisms $f_r\colon\Sigma(A_r)\actto W_r$.
Each $f_r$ is fixed by the $k=1$ case if $W_r\neq\tau_d$ and by terminality if $W_r=\tau_d$, so~\lk{section*.2675}{\textup{{\textup  {(iii)}}\null }} gives $\Psi(f)=f$.
Since $\tau_d$ is terminal, $\Psi=\id_{\Theta_d^{\Act}}$.
\end{proof}

\begin{theorem}[Full automorphism groups and trivial centres]
\label{thm:edict-full-automorphisms}
Let $n\geq0$ (\lk{notation.23.1.2}{Notation\nobreakspace 23.1.2\null }).
\begin{enumerate}[label=\textup{(\roman*)}]
  \item\ilb{item:edict-full-automorphisms-active-molecular-categories}
    Restriction along $\Mol_n\simeq(\Mol_n^+)^{\Act}$ induces equivalences
    \[
      \Aut(\Mol_n^+)\xrightarrow{\;\simeq\;}\Aut(\Mol_n)\;\simeq\;(\Z/2)^n,
    \]
    generated by $\opd{1},\ldots,\opd{n}$.
  \item\ilb{item:edict-full-automorphisms-contractibility-centers-identity-endomorphisms}
    $Z(\Mol_n^+)\simeq Z(\Mol_n)\simeq\ast$ and $\operatorname{End}_{\Fun(\Mol_n^+,\Mol_n^+)}(\id_{\Mol_n^+})\simeq\ast$.
  \item\ilb{item:edict-full-automorphisms-geometric-pasting-categories}
    $\Aut(\PastR[+]{n})\simeq\Aut(\PastR{n})\simeq(\Z/2)^n$, generated by the coordinate reflections $r_1,\ldots,r_n$.
\end{enumerate}
\end{theorem}
\begin{proof}[prf:edict-full-automorphisms]
\emph{Step~1: $\Aut(\Mol_n^+)\simeq(\Z/2)^n$ and $\operatorname{End}(\id_{\Mol_n^+})\simeq\ast$.}
Combining \lk{proposition.23.1.21}{Proposition\nobreakspace 23.1.21\null } and \lk{theorem.23.1.6}{Theorem\nobreakspace 23.1.6\null } gives the equivalences
\[
  \Aut(\Mol_n^+)\xleftarrow{\;\simeq\;}\Aut^{\Inert}_\Theta(\Mol_n^+)\xrightarrow{\;\simeq\;}(\Z/2)^n,
\]
generated by $\opd{1},\ldots,\opd{n}$, so $Z(\Mol_n^+)\simeq\Omega_{\id}\Aut(\Mol_n^+)\simeq\ast$.

Let $\eta\in\operatorname{End}_{\Fun(\Mol_n^+,\Mol_n^+)}(\id_{\Mol_n^+})$.
We verify in three steps that $\eta_X$ is an equivalence for every $X\in\Mol_n^+$:
\begin{enumerate}[label=\textup{(\alph*)}]
  \item \emph{$\eta|_{\Theta_n}\simeq\id_{\id_{\Theta_n}}$.}
  Induct on $k$ to show $\eta_{c_k}\simeq\id_{c_k}$ ($0\leq k\leq n$): $k=0$ holds by terminality of $c_0$ (\lk{section*.2618}{Proposition\nobreakspace 23.1.16\null \nobreakspace\textup{{\textup  {(i)}}\null }}); for $k\geq1$, factor $\eta_{c_k}=j\circ a$ in $\Theta_n$ (\lk{section*.776}{Proposition\nobreakspace 7.3.15\null \nobreakspace\textup{{\textup  {(iii)}}\null }}).
  If $j=\sigma_m^\epsilon$ ($m<k$), then $a\colon c_k\actto c_m$ equalizes $\sigma_{k-1}^-\neq\sigma_{k-1}^+$, contradicting $\eta_{c_k}\circ\sigma_{k-1}^\pm\simeq\sigma_{k-1}^\pm\circ\eta_{c_{k-1}}\simeq\sigma_{k-1}^\pm$.
  Thus $j\simeq\id_{c_k}$, and $\eta_{c_k}$ is an active endomorphism of the initial object $c_k$ of $(\walkingid^{n-k})^*\Mol_k$, forcing $\eta_{c_k}\simeq\id_{c_k}$.
  For every $T\in\Theta_n$, the inert supports $u_g\colon c_{\dim g}\inertto T$ of the generators exhibit $T\simeq\colim_{g\in(\Atom_n)_{/\Gen(T)}}c_{\dim g}$ in $\Catn{n}$ (\lk{corollary.3.3.19}{Corollary\nobreakspace 3.3.19\null }, \lk{lemma.20.7.4}{Lemma\nobreakspace 20.7.4\null }), and naturality on each $u_g$ gives $\eta_T\circ u_g\simeq u_g$.
  The mapping spaces of $\Theta_n\hookrightarrow\Catn{n}$ are discrete (\lk{section*.776}{Proposition\nobreakspace 7.3.15\null \nobreakspace\textup{{\textup  {(iii)}}\null }}, \lk{proposition.A.3.17}{Proposition\nobreakspace A.3.17\null }, \lk{proposition.A.3.18}{Proposition\nobreakspace A.3.18\null }), so $\Map(T,T)$ is the limit of the sets $\Map(c_{\dim g},T)$ and $\eta_T\simeq\id_T$.
  A natural transformation between functors into an ordinary category is determined by its components, so $\eta|_{\Theta_n}\simeq\id_{\id_{\Theta_n}}$.
  \item \emph{$\eta_X$ is active for every $X\in\Mol_n^+$.}
  Factoring $\eta_X\simeq j\circ a$, naturality on $m_X\colon c_n\actto X$ and $\eta_{c_n}\simeq\id_{c_n}$ give $j\circ(a\circ m_X)\simeq\id_X\circ m_X$, so uniqueness of $(\Act,\Inert)$-factorizations (\lk{theorem.7.1.41}{Theorem\nobreakspace 7.1.41\null } for $n\geq1$ and \lk{convention.7.1.47}{Convention\nobreakspace 7.1.47\null } for $n=0$) makes $j$ an equivalence.
  \item \emph{$\rho_n(\eta_X)\simeq\id_{\rho_n(X)}$.}
  For every $D\in\Catn{n}$, the presheaf $\mathcal R_n(D)=\Map_{\Catn{n}}(\rho_n(-),D)$ lies in $\Seg(\Mol_n^+)$ by \lk{proposition.5.1.8}{Proposition\nobreakspace 5.1.8\null } and \lk{theorem.7.4.7}{Theorem\nobreakspace 7.4.7\null }.
  Whiskering $\mathcal R_n(D)$ with $\eta^{\op}$ yields an endomorphism $\eta^*_{\mathcal R_n(D)}$ in $\Seg(\Mol_n^+)$ whose restriction to $\Theta_n$ is equivalent to $\id_{\mathcal R_n(D)|_{\Theta_n}}$ by~\textup{(a)}.
  Since $(-)|_{\Theta_n}\colon\Seg(\Mol_n^+)\xrightarrow{\simeq}\Seg(\Theta_n)$ is an equivalence (\lk{theorem.7.4.7}{Theorem\nobreakspace 7.4.7\null }, \lk{section*.526}{Theorem\nobreakspace 5.4.1\null \nobreakspace\textup{{\textup  {(ii)}}\null }}), $\eta^*_{\mathcal R_n(D)}\simeq\id_{\mathcal R_n(D)}$.
  Evaluating at $D=\rho_n(X)$ on $\id_{\rho_n(X)}\in\mathcal R_n(\rho_n(X))(X)$ yields $\rho_n(\eta_X)\simeq\id_{\rho_n(X)}$.
\end{enumerate}
Since $\eta_X$ is active by~\textup{(b)}, $(\Catn{n})_{c_n/}\to\Catn{n}$ is conservative, and $\Mol_n\hookrightarrow(\Catn{n})_{c_n/}$ is fully faithful, $\eta_X$ is an equivalence for every $X\in\Mol_n^+$; hence $\operatorname{End}_{\Fun(\Mol_n^+,\Mol_n^+)}(\id_{\Mol_n^+})\simeq Z(\Mol_n^+)\simeq\ast$.

\emph{Step~2: $\Aut(\Mol_n)\simeq(\Z/2)^n$ and $Z(\Mol_n)\simeq\ast$.}
By \lk{theorem.23.2.10}{Theorem\nobreakspace 23.2.10\null }, $\Aut(\Mol_n)$ is $0$-truncated with $Z(\Mol_n)\simeq\ast$, and by \lk{lemma.23.1.4}{Lemma\nobreakspace 23.1.4\null }, $\langle\opd{1},\ldots,\opd{n}\rangle\cong(\Z/2)^n$ injects into $\pi_0\Aut(\Mol_n)$.
We prove surjectivity on $\pi_0$ by induction on $n\geq0$.

For $n=0$, $\Mol_0\simeq\{\bullet\}$ (\lk{lemma.3.1.18}{Lemma\nobreakspace 3.1.18\null }).
For $n=1$, $\Mol_1\simeq\Delta^{\Act}$ (\lk{corollary.3.3.21}{Corollary\nobreakspace 3.3.21\null }).
Since $[1]=c_1$ is initial and $[0]=c_0$ is terminal, every $\Phi\in\Aut(\Mol_1)$ fixes both $[0]$ and $[1]$.
Every $[m]$ ($m\geq1$) is then distinguished by $\#\Hom_{\Delta^{\Act}}([m],[1])=m$, so $\Phi$ fixes all objects.
After composing with $\opd{1}$ if needed, $\Phi$ fixes both projections $p_{0,1},p_{0,2}\colon[2]\to[1]$ in $\Delta^{\Act}$, and \lk{lemma.23.3.21}{Lemma\nobreakspace 23.3.21\null } (at $d=1$) forces $\Phi\simeq\id_{\Mol_1}$.

Now let $n\geq2$, assume $\Aut(\Mol_k)\simeq(\Z/2)^k$ for $0\leq k<n$, and let $\Phi\in\Aut(\Mol_n)$.
By \lk{proposition.23.3.3}{Proposition\nobreakspace 23.3.3\null }, $\Phi$ restricts to an autoequivalence of $\walkingid^*\Mol_{n-1}\simeq\Mol_{n-1}$ (\lk{section*.278}{Theorem\nobreakspace 3.2.3\null \nobreakspace\textup{{\textup  {(iv)}}\null }}), which by induction is $\opd{S}$ for a unique $S\subseteq\{1,\ldots,n-1\}$.
Since each $\opd{k}$ ($k<n$) commutes with $\walkingid^*$ (\lk{section*.359}{Proposition\nobreakspace 4.2.2\null \nobreakspace\textup{{\textup  {(iii)}}\null }}) and is involutive, $\opd{S}\circ\Phi$ is the identity on $\walkingid^*\Mol_{n-1}$.
Composing further with $\opd{n}$ if necessary (\lk{proposition.23.3.8}{Proposition\nobreakspace 23.3.8\null }), assume that $\Phi$ satisfies \lk{hypothesis.23.3.9}{Hypothesis\nobreakspace 23.3.9\null }.
We verify both hypotheses of \lk{proposition.23.2.11}{Proposition\nobreakspace 23.2.11\null }:
\begin{enumerate}[label=\textup{(\arabic*)}]
  \item \emph{$\Phi|_{\Theta_n^{\Act}}\simeq\id_{\Theta_n^{\Act}}$.}
  Since $\Phi$ fixes $c_0,\ldots,c_n$ and commutes with all $\circ_i$ (\lk{proposition.23.3.20}{Proposition\nobreakspace 23.3.20\null }), $\Phi$ fixes every object of $\Theta_n^{\Act}$ (\lk{section*.776}{Proposition\nobreakspace 7.3.15\null \nobreakspace\textup{{\textup  {(iii)}}\null }}).
  By \lk{hypothesis.23.3.9}{Hypothesis\nobreakspace 23.3.9\null } and \lk{proposition.23.3.20}{Proposition\nobreakspace 23.3.20\null }, $\Phi|_{\Theta_n^{\Act}}$ satisfies the hypotheses of \lk{lemma.23.3.21}{Lemma\nobreakspace 23.3.21\null } (at $d=n$), giving $\Phi|_{\Theta_n^{\Act}}\simeq\id_{\Theta_n^{\Act}}$.
  \item \emph{Pointwise commutation with inert restrictions.}
  For $T\in\Theta_n$, let $\mathcal G(T)=(\Atom_n)_{/\Gen(T)}$ be its cell face poset (\lk{lemma.20.7.4}{Lemma\nobreakspace 20.7.4\null }); then $T\simeq\colim_{g\in\mathcal G(T)}c_{\dim(g)}$ in $\Catn{n}$ (\lk{corollary.3.3.19}{Corollary\nobreakspace 3.3.19\null }) and \lk{theorem.3.2.3}{Theorem\nobreakspace 3.2.3\null }\lk{section*.275}{\textup{{\textup  {(i)}}\null }}--\lk{section*.276}{\textup{{\textup  {(ii)}}\null }} give
  \[
    \Mol(T)
    \;\simeq\;
    \lim_{g\in\mathcal G(T)^{\op}}\Mol_{\dim(g)}
    \;\simeq\;
    \Mol(T_{\leq n-1})\mathop{\times}_{\prod_{g\in\Gen_n(T)}\partial\Mol_n}\prod_{g\in\Gen_n(T)}\Mol_n.
  \]
  Fixing $\theta\colon\partial\circ\Phi\xrightarrow{\simeq}\partial$ (\lk{section*.2660}{Proposition\nobreakspace 23.3.13\null \nobreakspace\textup{{\textup  {(iii)}}\null }}), define $\beta_T\in\Aut(\Mol(T))$ as the limit acting by $\Phi$ on each $g\in\Gen_n(T)$ and $\id$ on $\Mol(T_{\leq n-1})$, glued along $\theta$.
  Since $j^!$ corresponds under the limit description to restriction along the inclusion $\mathcal G(T')\to\mathcal G(T)$, and $\beta_T$ is defined termwise, we have $j^!\circ\beta_T\simeq\beta_{T'}\circ j^!$ for every inert $j\colon T'\inertto T$ in $\Theta_n$.
  We verify $\alpha_{\Phi,T}\simeq\beta_T$ by wreath induction on $T\in\Theta_n$ (\lk{proposition.A.3.15}{Proposition\nobreakspace A.3.15\null }).
  For $T=c_k$ ($k<n$), $\Mol(c_k)\simeq(\walkingid^*\Mol_{n-1})_{c_k/}$ gives $\alpha_{\Phi,c_k}\simeq\id=\beta_{c_k}$, while for $T=c_n$ we have $\alpha_{\Phi,c_n}=\Phi=\beta_{c_n}$.
  For $T=T_2\circ_i T_1$ along $c_i$ ($0\leq i<n$), the pair $(T_1,T_2)\in\cD_i\simeq(\Mol_n)_{(c_n\circ_i c_n)/}$ is fixed by Step~\textup{(1)} with undercategory $(\cD_i)_{(T_1,T_2)/}\simeq\Mol(T_1)\times_{\Mol_i}\Mol(T_2)\simeq\Mol(T)$ (\lk{lemma.23.2.5}{Lemma\nobreakspace 23.2.5\null }).
  Passing to undercategories at $(T_1,T_2)$ in $\widetilde\Phi_i\simeq\Phi\times_{\id_{\Mol_i}}\Phi$ (\lk{proposition.23.3.20}{Proposition\nobreakspace 23.3.20\null }) therefore yields $\alpha_{\Phi,T}\simeq\alpha_{\Phi,T_1}\times_{\id_{\Mol_i}}\alpha_{\Phi,T_2}\simeq\beta_{T_1}\times_{\id_{\Mol_i}}\beta_{T_2}\simeq\beta_T$.
  Here the gluing homotopy over $\Mol_i$ is contractibly unique because the restriction $j_i^!\colon\Mol(T)\to\Mol_i$ along $j_i\colon c_i\inertto T$ admits a fully faithful left adjoint (\lk{lemma.23.2.6}{Lemma\nobreakspace 23.2.6\null }), giving $\Aut(j_i^!)\simeq Z(\Mol_i)\simeq\ast$ (\lk{lemma.23.3.11}{Lemma\nobreakspace 23.3.11\null }, \lk{theorem.23.2.10}{Theorem\nobreakspace 23.2.10\null }).
  Consequently, for every inert $j\colon T'\inertto T$ in $\Theta_n$, we obtain $j^!\circ\alpha_{\Phi,T}\simeq j^!\circ\beta_T\simeq\beta_{T'}\circ j^!\simeq\alpha_{\Phi,T'}\circ j^!$.
\end{enumerate}
Applying \lk{proposition.23.2.11}{Proposition\nobreakspace 23.2.11\null } yields $\Phi\simeq\id_{\Mol_n}$, completing the induction.

\emph{Step~3: the restriction in~\lk{section*.2677}{\textup{{\textup  {(i)}}\null }} and assertion~\lk{section*.2679}{\textup{{\textup  {(iii)}}\null }}.}
By \lk{corollary.23.1.17}{Corollary\nobreakspace 23.1.17\null } and \lk{lemma.23.1.22}{Lemma\nobreakspace 23.1.22\null }, the restriction $\operatorname{res}_{\Act}\colon\Aut(\Mol_n^+)\to\Aut(\Mol_n)$ has homotopy fibre $Z(\Mol_n)\simeq\ast$ over $\id_{\Mol_n}$ and carries $\opd{1},\ldots,\opd{n}$ onto $\opd{1},\ldots,\opd{n}$, hence is an equivalence of discrete $\infty$-groups.
Transporting along \lk{theorem.19.7.2}{Theorem\nobreakspace 19.7.2\null }, \lk{theorem.15.4.2}{Theorem\nobreakspace 15.4.2\null }, \lk{theorem.23.2.15}{Theorem\nobreakspace 23.2.15\null }, and \lk{corollary.23.2.16}{Corollary\nobreakspace 23.2.16\null } gives $\Aut(\PastR[+]{n})\simeq\Aut(\PastR{n})\simeq(\Z/2)^n$ generated by $r_1,\ldots,r_n$.
\end{proof}

\begin{corollary}[Signs of an autoequivalence]
\label{cor:edict-signed-face-permutations}
Let $n\geq0$, and for every $0\leq a<n$ let $\pi_a$ be a permutation of the two-element set $\{\sigma_a^-,\sigma_a^+\}$ of inert arrows $c_a\inertto c_n$ in $\Mol_n^+$.
Then the space of autoequivalences of $\Mol_n^+$ that induce the permutation $\pi_a$ of $\{\sigma_a^-,\sigma_a^+\}$ for every $0\leq a<n$ is contractible.
The same holds for $\Mol_n$, where $\Phi\in\Aut(\Mol_n)$ acts on these arrows through its extension to $\Mol_n^+$ (\lk{section*.2677}{Theorem\nobreakspace 23.3.22\null \nobreakspace\textup{{\textup  {(i)}}\null }}).
\end{corollary}
\begin{proof}[prf:edict-signed-face-permutations]
By \lk{section*.2624}{Proposition\nobreakspace 23.1.20\null \nobreakspace\textup{{\textup  {(i)}}\null }}, $\sigma_a^-$ and $\sigma_a^+$ are the only inert arrows $c_a\inertto c_n$.
Every autoequivalence of $\Mol_n^+$ preserves inert arrows and globes (\lk{corollary.23.1.17}{Corollary\nobreakspace 23.1.17\null }, \lk{proposition.23.1.21}{Proposition\nobreakspace 23.1.21\null }), and the globes have no nontrivial automorphisms (\lk{proposition.A.3.16}{Proposition\nobreakspace A.3.16\null }), so $\Aut(\Mol_n^+)$ acts on each set $\{\sigma_a^-,\sigma_a^+\}$.
By \lk{section*.2677}{Theorem\nobreakspace 23.3.22\null \nobreakspace\textup{{\textup  {(i)}}\null }}, $\Aut(\Mol_n^+)$ is discrete with elements $\opd{S}$ for $S\subseteq\{1,\ldots,n\}$.
The element $\opd{S}$ exchanges $\sigma_a^-$ and $\sigma_a^+$ if and only if $a+1\in S$ (\lk{section*.357}{Proposition\nobreakspace 4.2.2\null \nobreakspace\textup{{\textup  {(i)}}\null }}).
Hence exactly one $\opd{S}$ induces the permutations $\pi_0,\ldots,\pi_{n-1}$.
The assertion for $\Mol_n$ follows from the equivalence $\Aut(\Mol_n^+)\simeq\Aut(\Mol_n)$.
\end{proof}

\begin{example}[Automorphisms in dimension one]
\label{ex:edict-automorphisms-dim-one}
For $n=1$, $\Mol_1^+\simeq\Delta$ (\lk{section*.776}{Proposition\nobreakspace 7.3.15\null \nobreakspace\textup{{\textup  {(iii)}}\null }}) and $\Mol_1\simeq\Delta^{\Act}$ (\lk{corollary.3.3.21}{Corollary\nobreakspace 3.3.21\null }), the subcategory of endpoint-preserving maps, and
\[
  \Aut(\Delta)\cong\Aut(\Delta^{\Act})\cong\Z/2,
\]
generated by the reversal $i\mapsto m-i$ of $[m]$, which is $\opd{1}$ and corresponds to $r_1\colon x\mapsto-x$ on $\PastR[+]{1}$ (\lk{corollary.20.1.10}{Corollary\nobreakspace 20.1.10\null }).
Explicitly, reversal fixes objects and sends $f\colon[m]\to[k]$ to $r_k\circ f\circ r_m$, where $r_m(i)=m-i$.
For $\Delta=\Theta_1$ (\lk{proposition.A.3.15}{Proposition\nobreakspace A.3.15\null }) this is the case $n=1$ of \lk{proposition.A.3.14}{Proposition\nobreakspace A.3.14\null }, and for $\Delta^{\Act}$ it is the case $n=1$ of \lk{theorem.23.3.22}{Theorem\nobreakspace 23.3.22\null }.
\end{example}

\endgroup 

\part{Gray Tensor Products}
\begingroup 
\nn{}

\chapter{Geometric Gray products}\label{chap:ggray}

Every finite list of flagged-stratified families that are finite polyhedral on $\R^n\times\DSt{k}\times P$ is simultaneously compactified by a PL flag isotopy fixing a prescribed spatial box (\lk{proposition.24.1.9}{Proposition\nobreakspace 24.1.9\null }), and the component fibre product of two flagged-stratified families over a common base is conically-PL stratified (\lk{theorem.24.1.23}{Theorem\nobreakspace 24.1.23\null }).
An invertible linear map $A\colon\FlagR{n}\to\R^n$ is flag-positive, $A\in\mathrm{GL}^{>0}(\FlagR{n},\R^n)$, if its leading principal minors are positive and, for every $0\leq q\leq n$, $\last_{n-q}\circ A^{-1}$ is injective on every $q$-alternating subset of $\R^n$ (\lk{definition.24.2.3}{Definition\nobreakspace 24.2.3\null }).
Equivalently, all its initial-column minors are positive (\lk{proposition.24.2.17}{Proposition\nobreakspace 24.2.17\null }).
For every base $B=\DSt{k}\times P$, $A^{-1}$ then maps $\Past_{\mathrm{alt}}^+(\R^n\times B)$ (\lk{definition.24.2.4}{Definition\nobreakspace 24.2.4\null }) into $\Past_{\mathrm{tame}}^+(\FlagR{n}\times B)$ (\lk{theorem.24.2.16}{Theorem\nobreakspace 24.2.16\null }).
The reversed fibre product $\otimes$ makes $\coprod_{n\geq0}\Past_{\mathrm{alt}}^+(\R^n)$ a strict graded monoid (\lk{proposition.24.2.27}{Proposition\nobreakspace 24.2.27\null }).
For every $A\in\mathrm{GL}^{>0}(\FlagR{n},\R^n)$ and $k\geq0$, the map $A^{-1}\colon\Past_{\mathrm{alt}}^+(\R^n)_k\to\Past_{\mathrm{tame}}^+(\FlagR{n})_k$ is a weak homotopy equivalence whose homotopy class does not depend on $A$, naturally in $k$ (\lk{theorem.24.2.41}{Theorem\nobreakspace 24.2.41\null }).
In Pascal coordinates $\Pasc_n$ (\lk{definition.24.2.19}{Definition\nobreakspace 24.2.19\null }), $\Pasc_m^{-1}(Z\times\R^{m-n})=\Pasc_n^{-1}Z\times\R^{m-n}$ for all $0\leq n\leq m$ (\lk{theorem.24.3.8}{Theorem\nobreakspace 24.3.8\null }).
A zigzag of levelwise weak homotopy equivalences with last arrow $\Pasc_\infty^{-1}=\colim_n\Pasc_n^{-1}\colon\colim_n\Past_{\mathrm{alt}}^+(\R^n)\to\colim_n\Past_{\mathrm{tame}}^+(\FlagR{n})$ relates the stable alternating monoid $\Past_{\mathrm{alt}}^+(\R^\omega)$ to $\colim_n\Past_{\mathrm{tame}}^+(\FlagR{n})$ (\lk{theorem.24.3.14}{Theorem\nobreakspace 24.3.14\null }).
Using clamped shell zooms (\lk{proposition.24.4.21}{Proposition\nobreakspace 24.4.21\null }), the inclusion $\iota\colon\Past_{\mathrm{tame}}^+(\FlagR{n})\to\PastR[+]{n}$ is a levelwise weak homotopy equivalence commuting strictly with stabilization (\lk{theorem.24.4.47}{Theorem\nobreakspace 24.4.47\null }).
The stable alternating product transports along the positive stable equivalence to the geometric Gray product (\lk{construction.24.5.7}{Construction\nobreakspace 24.5.7\null }).
Adapted frames compute this product at finite stages (\lk{corollary.24.5.10}{Corollary\nobreakspace 24.5.10\null }).

This chapter relies on \lk{section.A.9}{Section\nobreakspace A.9\null }, \lk{section.A.10}{Section\nobreakspace A.10\null }, \lk{section.A.11}{Section\nobreakspace A.11\null }, and \lk{section.A.13}{Section\nobreakspace A.13\null } of the literature appendix.

\section{Polyhedral flag compactness and stratified fibre products}\label{sec:ggray-polyhedral-fprod}

For $n\geq1$, every finite polyhedral flagged-stratified partition of $\FlagR{n}$ is flag-compact (\lk{theorem.24.1.8}{Theorem\nobreakspace 24.1.8\null }), and every finite list of finite polyhedral flagged-stratified families on $\R^n\times\DSt{k}\times P$ is compactified by one PL flag isotopy over $\DSt{k}\times P$ (\lk{proposition.24.1.9}{Proposition\nobreakspace 24.1.9\null }).
The component fibre product of flagged-stratified families is again conically-PL stratified (\lk{theorem.24.1.23}{Theorem\nobreakspace 24.1.23\null }).

\begin{convention}[Coordinates and parameter polytopes]
\label{conv:ggray-coordinates}
For $n\geq0$, $0\leq q\leq n$, and $x\in\R^n$, write $x_{\leq q}=(x_1,\ldots,x_q)$ and $x_{>q}=\last_{n-q}(x)=(x_{q+1},\ldots,x_n)$, as in \lk{chapter.13}{Chapter\nobreakspace 13\null } and \lk{chapter.18}{Chapter\nobreakspace 18\null }.
Euclidean spaces carry the sup norm $\norm{\cdot}_\infty$, which is $0$ on $\R^0$.
For a closed interval $I=[a,b]$ with $a\leq b$ and $t\in\R$, write $\clamp_I(t)=\max\{a,\min\{b,t\}\}$; put $\clamp_r=\clamp_{[-r,r]}$ for $r\in[0,\infty)$ and $\clamp_\infty=\id_\R$.
For a closed coordinate box $D\subseteq\R^n$, $\clamp_D\colon\R^n\to D$ is the coordinatewise clamp of \lk{notation.17.1.2}{Notation\nobreakspace 17.1.2\null }.
Fix an increasing PL homeomorphism $\varrho\colon[0,1)\to[0,\infty)$ with $\varrho(0)=0$, extended by $\varrho(1)=\infty$, so that $\clamp_{\varrho(1)}=\id_\R$.
For a parameter polytope $P$ (\lk{definition.11.2.39}{Definition\nobreakspace 11.2.39\null }), the space $B=\DSt{k}\times P$ carries its row stratification $B_j=\Row_j^k\times P$ ($0\leq j\leq k$).
Unless declared otherwise, $P$ denotes a parameter polytope, $B$ a base $\DSt{k}\times P$, $A$ a flag-positive matrix, $q$ a codimension, and $\delta^n_j$ an ordered coface.
Where boxes are called $B$ and the base is called $B_0$, its rows are written $\Row_j^k\times P$.
\end{convention}

\begin{definition}[Finite polyhedral partitions]
\label{def:ggray-finite-polyhedral}
A \emph{relatively open convex polyhedron} of $\R^M$ is a nonempty subset defined by finitely many affine equalities and strict affine inequalities.
A partition $\mathcal P$ of a subset $X\subseteq\R^M$ is \emph{finite polyhedral} if there is a finite partition of $X$ into relatively open convex polyhedra such that each piece of $\mathcal P$ is a union of pieces of that finite partition.
\end{definition}

\begin{definition}[Hyperplane arrangements and their faces]
\label{def:ggray-hyperplane-arrangements}
A \emph{hyperplane arrangement} in $\R^M$ is a finite set $G$ of affine hyperplanes of $\R^M$, with affine defining functions $\ell_h\colon\R^M\to\R$ ($h\in G$).
The \emph{faces} of $G$ are the nonempty fibres of $z\mapsto(\operatorname{sgn}\ell_h(z))_{h\in G}$.
A partition $\mathcal P$ of $X\subseteq\R^M$ is \emph{refined by} $G$ if each piece of $\mathcal P$ is a union of sets $F\cap X$ for faces $F$ of $G$.
\end{definition}

\begin{lemma}[Faces of hyperplane arrangements]
\label{lem:ggray-arrangement-faces}
The faces of a hyperplane arrangement $G$ in $\R^M$ (\lk{definition.24.1.3}{Definition\nobreakspace 24.1.3\null }) partition $\R^M$ into finitely many relatively open convex polyhedra (\lk{definition.24.1.2}{Definition\nobreakspace 24.1.2\null }).
If $G\subseteq G'$ are hyperplane arrangements in $\R^M$, every partition refined by $G$ is refined by $G'$.
\end{lemma}
\begin{proof}[prf:ggray-arrangement-faces]
Each sign vector prescribes one affine equality or strict affine inequality for each hyperplane of $G$.
There are finitely many sign vectors, and their nonempty fibres partition $\R^M$.
The faces of an arrangement do not depend on its defining functions, so we may choose those of $G'$ to extend those of $G$.
Restriction of sign vectors from $G'$ to $G$ expresses each face of $G$ as a union of faces of $G'$.
\end{proof}

\begin{lemma}[Finite polyhedral partitions are refined by arrangements]
\label{lem:ggray-arrangement-refinement}
Let $\mathcal P$ be a partition of $X\subseteq\R^M$.
If $\mathcal P$ is finite polyhedral (\lk{definition.24.1.2}{Definition\nobreakspace 24.1.2\null }), then there exists a hyperplane arrangement $G$ in $\R^M$ (\lk{definition.24.1.3}{Definition\nobreakspace 24.1.3\null }) such that $X$ and every piece of $\mathcal P$ are unions of faces of $G$; in particular, $\mathcal P$ is refined by $G$.
Conversely, if $X$ is a union of faces of a hyperplane arrangement $G$ in $\R^M$ and $\mathcal P$ is refined by $G$, then $\mathcal P$ is finite polyhedral.
\end{lemma}
\begin{proof}[prf:ggray-arrangement-refinement]
If $\mathcal P$ is finite polyhedral, choose a finite partition $\mathcal Q$ of $X$ into relatively open convex polyhedra such that each piece of $\mathcal P$ is a union of pieces of $\mathcal Q$.
Let $G$ consist of the zero sets of the nonconstant affine functions occurring in the defining equations and strict inequalities of the cells of $\mathcal Q$, with one defining function for each hyperplane.
Every constant function occurring in these conditions satisfies them, since every cell is nonempty.
Hence membership of a point of $\R^M$ in a given cell depends only on the signs of the defining functions of $G$, and each cell, $X$, and every piece of $\mathcal P$ is a union of faces of $G$.
Conversely, if $X$ is a union of faces of $G$, these faces partition $X$ into finitely many relatively open convex polyhedra (\lk{lemma.24.1.4}{Lemma\nobreakspace 24.1.4\null }) of which the pieces of every $G$-refined partition are unions.
\end{proof}

\begin{lemma}[Order-equivalent PL functions are matched by a fibrewise PL homeomorphism]
\label{lem:ggray-sheet-matching}
Let $m,N\geq0$, let $B$ be a nonempty compact convex polytope, put $Y=\R^m\times B$, and let $C\subseteq Y$ be a closed subpolyhedron (\lk{definition.11.1.6}{Definition\nobreakspace 11.1.6\null }).
Let $a_1,\ldots,a_N,b_1,\ldots,b_N\colon Y\to\R$ be PL functions such that for every $1\leq h\leq N$, $a_h|_C=b_h|_C$, and for every $y\in Y$ and all $1\leq h,h'\leq N$,
\[
  \operatorname{sgn}\bigl(a_h(y)-a_{h'}(y)\bigr)=\operatorname{sgn}\bigl(b_h(y)-b_{h'}(y)\bigr).
\]
Then there exists a PL homeomorphism $\varphi\colon\R\times Y\xrightarrow{\cong}\R\times Y$ over $Y$, strictly increasing in the first coordinate on every fibre $\R\times\{y\}$ ($y\in Y$), such that $\varphi|_{\R\times C}=\id_{\R\times C}$ and, for every $y\in Y$ and every $1\leq h\leq N$,
\[
  \varphi\bigl(a_h(y),y\bigr)=\bigl(b_h(y),y\bigr).
\]
\end{lemma}
\begin{proof}[prf:ggray-sheet-matching]
If $N=0$, take $\varphi=\id_{\R\times Y}$.
Assume $N\geq1$, and define the PL functions $a_0,a_{N+1},b_0,b_{N+1}\colon Y\to\R$ by
\[
  a_0=\min_{1\leq h\leq N}a_h-1,
  \quad
  a_{N+1}=\max_{1\leq h\leq N}a_h+1,
  \quad
  b_0=\min_{1\leq h\leq N}b_h-1,
  \quad
  b_{N+1}=\max_{1\leq h\leq N}b_h+1.
\]
Then $Y$ is a locally finite polyhedron (\lk{definition.11.1.6}{Definition\nobreakspace 11.1.6\null }, \lk{definition.11.1.22}{Definition\nobreakspace 11.1.22\null }), the enlarged lists agree on $C$, and for every $y\in Y$ and all $0\leq h,h'\leq N+1$ we have $a_0(y)\leq a_h(y)\leq a_{N+1}(y)$, $a_0(y)<a_{N+1}(y)$, and $\operatorname{sgn}(a_h(y)-a_{h'}(y))=\operatorname{sgn}(b_h(y)-b_{h'}(y))$.
Put $X_a=\{(x,y)\in\R\times Y:a_0(y)\leq x\leq a_{N+1}(y)\}$ and $X_b=\{(z,y)\in\R\times Y:b_0(y)\leq z\leq b_{N+1}(y)\}$.
Because $X_a|_C=X_b|_C$, applying \lk{section*.1644}{Lemma\nobreakspace 14.3.2\null \nobreakspace\textup{{\textup  {(i)}}\null }} to $\id_{X_a|_C}$ yields a PL homeomorphism $H\colon X_a\xrightarrow{\cong}X_b$ over $Y$, strictly increasing in the first coordinate on every fibre, such that $H|_{X_a|_C}=\id_{X_a|_C}$ and, for every $y\in Y$ and every $0\leq h\leq N+1$, $H(a_h(y),y)=(b_h(y),y)$.
Extend $H$ to $\varphi\colon\R\times Y\to\R\times Y$ by
\[
  \varphi(x,y)=
  \left\{\begin{equations*}[l'l][t]
    \bigl(x-a_0(y)+b_0(y),\,y\bigr), & x\leq a_0(y),\\
    H(x,y), & a_0(y)\leq x\leq a_{N+1}(y),\\
    \bigl(x-a_{N+1}(y)+b_{N+1}(y),\,y\bigr), & x\geq a_{N+1}(y).
  \end{equations*}\right.
\]
The three domains are closed subpolyhedra (\lk{lemma.11.1.24}{Lemma\nobreakspace 11.1.24\null }), and the three pieces agree on $\{x=a_0(y)\}$ and $\{x=a_{N+1}(y)\}$.
Their inverses, defined on $\{z\leq b_0(y)\}$, $X_b$, and $\{z\geq b_{N+1}(y)\}$, agree on $\{z=b_0(y)\}$ and $\{z=b_{N+1}(y)\}$.
Hence $\varphi$ and the map glued from these inverses are PL (\lk{section*.1266}{Lemma\nobreakspace 11.1.38\null \nobreakspace\textup{{\textup  {(ii)}}\null }}) and inverse to each other.
Each piece is strictly increasing in $x$ on every fibre $\R\times\{y\}$, and $\varphi|_{\R\times C}=\id_{\R\times C}$ because $a_0|_C=b_0|_C$ and $a_{N+1}|_C=b_{N+1}|_C$.
\end{proof}

\begin{proposition}[Arrangement-refined partitions are translation-invariant outside a box]
\label{prop:ggray-arrangement-invariance}
Let $n\geq1$, $m\geq0$, let $B\subseteq\R^m$ be a nonempty compact convex polytope, let $H$ be a hyperplane arrangement in $\R^n\times\R^m$ (\lk{definition.24.1.3}{Definition\nobreakspace 24.1.3\null }), and let $M\geq0$.
Then there exist $R>M$ and a PL flag homeomorphism
\[
  \Phi\colon\R^n\times B\xrightarrow{\;\cong\;}\R^n\times B
  \qquad\text{over }B
\]
(\lk{definition.13.2.3}{Definition\nobreakspace 13.2.3\null }) such that $\Phi|_{[-M,M]^n\times B}=\id_{[-M,M]^n\times B}$ and, for all $1\leq i\leq n$, $\epsilon\in\{\pm1\}$, $b\in B$, $z\in\R^n$, and $t\in\R$ satisfying $\epsilon z_i>R$ and $\epsilon(z_i+t)>R$, the points $\Phi^{-1}(z,b)$ and $\Phi^{-1}(z+te_i,b)$ lie in the same face of $H$.
In particular, they lie in the same piece of every partition of $\R^n\times B$ refined by $H$.
\end{proposition}
\begin{proof}[prf:ggray-arrangement-invariance]
For $0\leq j\leq n$, identify $\R^j$ with the trailing spatial coordinates $(x_{n-j+1},\ldots,x_n)$.
For $1\leq j\leq n$, write points of $\R^j\times\R^m$ as $(x,y,b)$ with $x=x_{n-j+1}\in\R$, $y\in\R^{j-1}$, and $b\in\R^m$, and put $\pi_j(x,y,b)=(y,b)$.
Call an affine hyperplane $h$ of $\R^j\times\R^m$ \emph{vertical} if $h=\pi_j^{-1}(h')$ for an affine hyperplane $h'$ of $\R^{j-1}\times\R^m$, and \emph{nonvertical} otherwise; every nonvertical hyperplane has the form $h=\{x=a_h(y,b)\}$ for a unique affine function $a_h\colon\R^{j-1}\times\R^m\to\R$.
The projected arrangements $H_j$ constructed in Step~1 form the semilinear cylindrical decomposition of $H$ (cf.\ \cite[{Chapter~1, \S7 and Chapter~3, \S2}]{Dri98}).

\emph{Step~1: construction of the projected arrangements $H_j$.}
Set $H_n=H$.
For $j=n,\ldots,1$, define $H_{j-1}$ to consist of all affine hyperplanes $h'$ of $\R^{j-1}\times\R^m$ with $\pi_j^{-1}(h')\in H_j$ together with all hyperplanes $\{a_h=a_{h'}\}$ for nonvertical $h,h'\in H_j$ such that $a_h-a_{h'}$ is nonconstant.
Let $N_j\subseteq H_j$ be the set of nonvertical hyperplanes.
For every $1\leq j\leq n$:
\begin{enumerate}[label=\textup{(\arabic*)}]
  \item for all $h,h'\in N_j$, the sign of $a_h-a_{h'}$ is constant on every face of $H_{j-1}$; since $a_h-a_{h'}$ is affine, it is constant or its zero set belongs to $H_{j-1}$, so its sign is constant on every face of $H_{j-1}$;
  \item if $(y,b)$ and $(y',b')$ lie in the same face of $H_{j-1}$ and, for every $h\in N_j$, $\operatorname{sgn}(x-a_h(y,b))=\operatorname{sgn}(x'-a_h(y',b'))$, then $(x,y,b)$ and $(x',y',b')$ lie in the same face of $H_j$; indeed, every hyperplane of $H_j$ is either vertical, hence determined by $H_{j-1}$, or nonvertical, hence of the form $\{x=a_h\}$ with $h\in N_j$.
\end{enumerate}

\emph{Step~2: construction of $\Phi_j$ and $R_j$ by induction on $j$.}
We prove by induction on $0\leq j\leq n$ that there exist $R_j>M$ and a PL homeomorphism $\Phi_j\colon\R^j\times B\xrightarrow{\cong}\R^j\times B$ over $B$, which is a PL flag homeomorphism when $j\geq1$, such that $\Phi_j|_{[-M,M]^j\times B}=\id$ and, for all $1\leq p\leq j$, $\epsilon\in\{\pm1\}$, $b\in B$, $\eta\in\R^j$, and $t\in\R$ satisfying $\epsilon\eta_p>R_j$ and $\epsilon(\eta_p+t)>R_j$, the points $\Phi_j^{-1}(\eta,b)$ and $\Phi_j^{-1}(\eta+te_p,b)$ lie in the same face of $H_j$.
For $j=0$, take $\Phi_0=\id_B$ and $R_0=M+1$; the spatial condition is vacuous.

Assume the claim for $j-1$ ($1\leq j\leq n$), and set $\Psi=\Phi_{j-1}$, $L=R_{j-1}+1>M$, $Y=\R^{j-1}\times B$, and $C=[-M,M]^{j-1}\times B$.
Define $c\colon Y\to Y$ by $c(\eta,b)=(\clamp_{[-L,L]^{j-1}}(\eta),b)$ (\lk{convention.24.1.1}{Convention\nobreakspace 24.1.1\null }), with $c=\id_B$ when $j=1$, and put $\sigma=\Psi^{-1}\circ c\circ\Psi\colon Y\to Y$.
For every $(\eta,b)\in Y$, passing from $\eta$ to $\clamp_{[-L,L]^{j-1}}(\eta)$ one coordinate at a time changes only coordinates $1\leq p\leq j-1$ with $\abs{\eta_p}>L=R_{j-1}+1$; for each such $p$, putting $\epsilon=\operatorname{sgn}(\eta_p)$, that step moves within $\{w\in\R^{j-1}:\epsilon w_p>R_{j-1}\}$.
By the induction hypothesis, $\Psi^{-1}(\eta,b)$ and $\Psi^{-1}(c(\eta,b))$ lie in the same face of $H_{j-1}$.
Hence, for every $u\in Y$, $u$ and $\sigma(u)$ lie in the same face of $H_{j-1}$.
Because $\Psi|_C=\id_C$ and $L>M$, we have $\sigma|_C=\id_C$.
Moreover, $\sigma(Y)=\Psi^{-1}([-L,L]^{j-1}\times B)$ is compact.

For every $h\in N_j$, define $b_h=a_h\circ\sigma\colon Y\to\R$.
For every $h\in N_j$, we have $b_h|_C=a_h|_C$; by~\textup{(1)}, for every $u\in Y$ and all $h,h'\in N_j$, $\operatorname{sgn}(b_h(u)-b_{h'}(u))=\operatorname{sgn}(a_h(u)-a_{h'}(u))$.
Let $\varphi\colon\R\times Y\xrightarrow{\cong}\R\times Y$ over $Y$ be given by \lk{lemma.24.1.6}{Lemma\nobreakspace 24.1.6\null }, and write $\varphi(x,u)=(\tilde\varphi(x,u),u)$.
Define $\Phi_j\colon\R\times Y\to\R\times Y$ by
\[
  \Phi_j(x,u)=\bigl(\tilde\varphi(x,u),\,\Psi(u)\bigr).
\]
Then $\Phi_j$ is a PL bijection over $B$, upper triangular, and strictly increasing in every spatial coordinate on every fibre, hence a PL flag homeomorphism of $\R^j\times B$ over $B$ (\lk{definition.13.2.3}{Definition\nobreakspace 13.2.3\null }, \lk{lemma.13.2.7}{Lemma\nobreakspace 13.2.7\null }).
Because $\varphi|_{\R\times C}=\id_{\R\times C}$ and $\Psi|_C=\id_C$, we have $\Phi_j|_{\R\times C}=\id_{\R\times C}$; in particular, $\Phi_j|_{[-M,M]^j\times B}=\id$.

Because $\sigma(Y)$ is compact, every continuous function $b_h=a_h\circ\sigma$ is bounded on $Y$.
Choose $R_j\geq L$ such that for every $h\in N_j$, $R_j>\sup_{u\in Y}\abs{b_h(u)}$.
For every $(\xi,v)\in\R\times Y$ and $(x,u)=\Phi_j^{-1}(\xi,v)$, strict monotonicity of $\tilde\varphi(-,u)$ and $\tilde\varphi(a_h(u),u)=b_h(u)$ yield, for every $h\in N_j$, the sign identity
\[
  \operatorname{sgn}\bigl(x-a_h(u)\bigr)=\operatorname{sgn}\bigl(\xi-b_h(u)\bigr).
\]
Fix $\epsilon\in\{\pm1\}$, $\xi\in\R$, $v=(\eta,b)\in Y$, and $t\in\R$.
If $\epsilon\xi>R_j$ and $\epsilon(\xi+t)>R_j$, then $\Phi_j^{-1}(\xi,v)=(x,u)$ and $\Phi_j^{-1}(\xi+t,v)=(x',u)$ share $u=\Psi^{-1}(v)$ and satisfy, for every $h\in N_j$, $\operatorname{sgn}(x-a_h(u))=\epsilon=\operatorname{sgn}(x'-a_h(u))$; hence they lie in the same face of $H_j$ by~\textup{(2)}.
If $j\geq2$, $1\leq p\leq j-1$, $v'=(\eta+te_p,b)$, $\epsilon\eta_p>R_j$, and $\epsilon(\eta_p+t)>R_j$, then $R_j\geq L>R_{j-1}$ gives by induction that $u=\Psi^{-1}(v)$ and $u'=\Psi^{-1}(v')$ lie in the same face of $H_{j-1}$, while $R_j\geq L$ gives $c(v)=c(v')$, hence $\sigma(u)=\sigma(u')$ and, for every $h\in N_j$, $b_h(u)=b_h(u')$.
By the displayed sign identity and~\textup{(2)}, $\Phi_j^{-1}(\xi,v)$ and $\Phi_j^{-1}(\xi,v')$ then lie in the same face of $H_j$.
This completes the induction, and taking $\Phi=\Phi_n$ and $R=R_n>M$ proves the proposition.
\end{proof}

\begin{theorem}[Finite polyhedral flagged-stratified partitions are flag-compact]
\label{thm:ggray-flag-compact}
Let $n\geq1$.
Every finite polyhedral flagged-stratified partition $E$ of $\FlagR{n}$ (\lk{definition.13.2.25}{Definition\nobreakspace 13.2.25\null }, \lk{definition.24.1.2}{Definition\nobreakspace 24.1.2\null }) is flag-compact (\lk{definition.13.6.3}{Definition\nobreakspace 13.6.3\null }).
\end{theorem}
\begin{proof}[prf:ggray-flag-compact]
By \lk{lemma.24.1.5}{Lemma\nobreakspace 24.1.5\null }, $E$ is refined by a hyperplane arrangement $H$ in $\R^n$; let $\Phi$ and $R>0$ be given by \lk{proposition.24.1.7}{Proposition\nobreakspace 24.1.7\null } with $m=0$, $B=\{\bullet\}$, and $M=0$.
The partition $E$ is a substratification of $\R^n$ (\lk{corollary.13.4.44}{Corollary\nobreakspace 13.4.44\null }).
Since $\Phi^{-1}$ is a PL flag homeomorphism (\lk{corollary.13.2.8}{Corollary\nobreakspace 13.2.8\null }), $\Phi(E)=(\Phi^{-1})^*E$ is a flagged-stratified partition of $\FlagR{n}$ with the same dimensions (\lk{proposition.13.5.3}{Proposition\nobreakspace 13.5.3\null }, \lk{section*.1476}{Lemma\nobreakspace 13.5.4\null \nobreakspace\textup{{\textup  {(i)}}\null }}).
Whenever $z$ and $z+te_i$ satisfy $\epsilon z_i>R$ and $\epsilon(z_i+t)>R$, the points $\Phi^{-1}(z)$ and $\Phi^{-1}(z+te_i)$ lie in one piece $S$ of $E$, so $z$ and $z+te_i$ lie in $\Phi(S)$.
Hence $\Phi(E)\in\Past(\FlagR{n})$ with end radius $R$ (\lk{definition.13.6.2}{Definition\nobreakspace 13.6.2\null }).
\end{proof}

\begin{proposition}[Simultaneous compactification of finite polyhedral flagged families]
\label{prop:ggray-compact-flagged-families}
Let $n,k\geq0$, let $P$ be a parameter polytope (\lk{convention.24.1.1}{Convention\nobreakspace 24.1.1\null }), put $B=\DSt{k}\times P$, and let $M\geq0$.
For every finite list $E_1,\ldots,E_r$ of flagged-stratified families of dimension $n$ over $B$ (\lk{definition.13.2.25}{Definition\nobreakspace 13.2.25\null }) that are finite polyhedral partitions of $\R^n\times B$ (\lk{definition.24.1.2}{Definition\nobreakspace 24.1.2\null }), there exists a PL homeomorphism
\[
  \widetilde\Phi\colon\R^n\times B\times[0,1]\xrightarrow{\;\cong\;}\R^n\times B\times[0,1]
  \qquad\text{over }B\times[0,1],
\]
which is a PL flag homeomorphism when $n\geq1$ (\lk{definition.13.2.3}{Definition\nobreakspace 13.2.3\null }), with slices $\Phi_s=\pr_{\R^n\times B}\circ\widetilde\Phi(-,-,s)\colon\R^n\times B\xrightarrow{\cong}\R^n\times B$ ($s\in[0,1]$), such that:
\begin{enumerate}[label=\textup{(\roman*)}]
  \item\ilb{item:ggray-compact-flagged-families-fixed-box}
    $\Phi_0=\id_{\R^n\times B}$, and for every $s\in[0,1]$, $\Phi_s|_{[-M,M]^n\times B}=\id_{[-M,M]^n\times B}$;
  \item\ilb{item:ggray-compact-flagged-families-compact-endpoints}
    for every $1\leq\nu\leq r$, $\Phi_1(E_\nu)\in\Past(\FlagR{n}\times B)$ (\lk{definition.13.6.2}{Definition\nobreakspace 13.6.2\null });
  \item\ilb{item:ggray-compact-flagged-families-escape-isotopy}
    for every $1\leq\nu\leq r$, the partition $\mathcal E_\nu=\widetilde\Phi(E_\nu\times[0,1])$, whose slice at $s\in[0,1]$ is $\Phi_s(E_\nu)$, belongs to $\Past^+\bigl(\FlagR{n}\times\DSt{k}\times(P\times[0,1])\bigr)$ (\lk{definition.13.6.4}{Definition\nobreakspace 13.6.4\null }).
\end{enumerate}
\end{proposition}
\begin{proof}[prf:ggray-compact-flagged-families]
If $n=0$, then every $E_\nu$ is the row stratification of $B$ (\lk{definition.13.2.25}{Definition\nobreakspace 13.2.25\null }), so $\widetilde\Phi=\id_{B\times[0,1]}$ satisfies~\lk{section*.2687}{\textup{{\textup  {(i)}}\null }}--\lk{section*.2689}{\textup{{\textup  {(iii)}}\null }} (\lk{definition.13.6.2}{Definition\nobreakspace 13.6.2\null }, \lk{definition.13.6.4}{Definition\nobreakspace 13.6.4\null }).
Assume $n\geq1$.

\emph{Step~1: compactification $\Phi$ and membership $E_\nu\in\Past^+(\FlagR{n}\times B)$.}
Using the cumulative coordinates of \lk{definition.13.4.1}{Definition\nobreakspace 13.4.1\null } on $\DSt{k}$ and an affine embedding of $P$, view $B=\DSt{k}\times P$ as a nonempty compact convex polytope in $\R^m$ for some $m\geq0$.
By \lk{lemma.24.1.5}{Lemma\nobreakspace 24.1.5\null }, each $E_\nu$ ($1\leq\nu\leq r$) is refined by a hyperplane arrangement $H_\nu$ in $\R^n\times\R^m$.
Put $H=\bigcup_{\nu=1}^r H_\nu$; then every $E_\nu$ is refined by $H$ (\lk{lemma.24.1.4}{Lemma\nobreakspace 24.1.4\null }).
Apply \lk{proposition.24.1.7}{Proposition\nobreakspace 24.1.7\null } to $H$, $B\subseteq\R^m$, and $M\geq0$ to obtain $R>M$ and a PL flag homeomorphism $\Phi\colon\R^n\times B\xrightarrow{\cong}\R^n\times B$ over $B$ satisfying $\Phi|_{[-M,M]^n\times B}=\id_{[-M,M]^n\times B}$.

Fix $1\leq\nu\leq r$.
The family $E_\nu$ is a substratification of $\R^n\times B$ (\lk{corollary.13.4.44}{Corollary\nobreakspace 13.4.44\null }).
Since $\Phi^{-1}$ is a PL flag homeomorphism over $B$ (\lk{corollary.13.2.8}{Corollary\nobreakspace 13.2.8\null }), $\Phi(E_\nu)=(\Phi^{-1})^*E_\nu$ is a flagged-stratified family over $B$ (\lk{proposition.13.5.3}{Proposition\nobreakspace 13.5.3\null }, \lk{section*.1476}{Lemma\nobreakspace 13.5.4\null \nobreakspace\textup{{\textup  {(i)}}\null }}).
Whenever $1\leq i\leq n$, $\epsilon\in\{\pm1\}$, $b\in B$, $z\in\R^n$, and $t\in\R$ satisfy $\epsilon z_i>R$ and $\epsilon(z_i+t)>R$, the points $\Phi^{-1}(z,b)$ and $\Phi^{-1}(z+te_i,b)$ lie in the same face of $H$, hence in the same stratum of $E_\nu$, so $(z,b)$ and $(z+te_i,b)$ lie in the same stratum of $\Phi(E_\nu)$.
Therefore $\Phi(E_\nu)\in\Past(\FlagR{n}\times B)$ (\lk{definition.13.6.2}{Definition\nobreakspace 13.6.2\null }), hence $\Phi(E_\nu)\in\Past^+(\FlagR{n}\times B)$ (\lk{theorem.13.10.4}{Theorem\nobreakspace 13.10.4\null }), and pulling back along $\Phi$ yields $E_\nu=\Phi^*\bigl(\Phi(E_\nu)\bigr)\in\Past^+(\FlagR{n}\times B)$ (\lk{lemma.18.1.15}{Lemma\nobreakspace 18.1.15\null }).

\emph{Step~2: $\widetilde\Phi$ is a PL flag isotopy satisfying~\lk{section*.2687}{\textup{{\textup  {(i)}}\null }} and~\lk{section*.2688}{\textup{{\textup  {(ii)}}\null }}.}
Write $\Phi(x,b)=\bigl(h_1(x_{\geq1},b),\ldots,h_n(x_n,b),b\bigr)$.
Using the increasing PL homeomorphism $\varrho\colon[0,1)\to[0,\infty)$ with $\varrho(0)=0$ and $\varrho(1)=\infty$ of \lk{convention.24.1.1}{Convention\nobreakspace 24.1.1\null }, define $\widetilde\Phi(x,b,s)=\bigl(\widetilde h_1(x_{\geq1},b,s),\ldots,\widetilde h_n(x_n,b,s),b,s\bigr)$ by setting, for every $1\leq\ell\leq n$,
\[
  \widetilde h_\ell(x_{\geq\ell},b,s)=
  \left\{\begin{equations*}[l'l][t]
    \clamp_{[x_\ell-\varrho(s),\,x_\ell+\varrho(s)]}\bigl(h_\ell(x_{\geq\ell},b)\bigr), & 0\leq s<1,\\
    h_\ell(x_{\geq\ell},b), & s=1.
  \end{equations*}\right.
\]
On $\R^n\times B\times[0,1)$, each $\widetilde h_\ell$ is a composite of $\max$, $\min$, $h_\ell$, and $\varrho$, hence PL (\lk{proposition.A.11.13}{Proposition\nobreakspace A.11.13\null }, \lk{lemma.11.1.13}{Lemma\nobreakspace 11.1.13\null }).
It remains to treat the points with $s=1$.
For $D>0$, the box $K=[-D,D]^n\times B$ is a compact subpolyhedron, so there exists $C>0$ with $\abs{h_\ell(x_{\geq\ell},b)-x_\ell}\leq C$ for all $(x,b)\in K$ and $1\leq\ell\leq n$.
Put $s_0=\varrho^{-1}(C)\in(0,1)$.
For $(x,b)\in K$ and $s\in[s_0,1)$ we have $\varrho(s)\geq C$, hence $\widetilde h_\ell(x_{\geq\ell},b,s)=h_\ell(x_{\geq\ell},b)$.
Thus $\widetilde\Phi$ agrees on $K\times[s_0,1]$ with the PL map $\Phi\times\id_{[0,1]}$ (\lk{lemma.11.1.23}{Lemma\nobreakspace 11.1.23\null }).
The sets $(-D,D)^n\times B\times(s_0,1]$, for all $D>0$, and $\R^n\times B\times[0,1)$ form an open cover of $\R^n\times B\times[0,1]$ on whose members $\widetilde\Phi$ is PL, so $\widetilde\Phi$ is PL (\lk{section*.1265}{Lemma\nobreakspace 11.1.38\null \nobreakspace\textup{{\textup  {(i)}}\null }}).

For fixed $1\leq\ell\leq n$, $x_{>\ell}\in\R^{n-\ell}$, $b\in B$, and $s\in[0,1)$, the functions $x_\ell\mapsto x_\ell\pm\varrho(s)$ and $x_\ell\mapsto h_\ell(x_\ell,x_{>\ell},b)$ are strictly increasing, so $x_\ell\mapsto\widetilde h_\ell(x_\ell,x_{>\ell},b,s)$ is strictly increasing; because $\abs{\widetilde h_\ell(x_\ell,x_{>\ell},b,s)-x_\ell}\leq\varrho(s)$, it is also surjective onto $\R$.
At $s=1$, $x_\ell\mapsto h_\ell(x_\ell,x_{>\ell},b)$ is a strictly increasing bijection $\R\to\R$.
Therefore $\widetilde\Phi$ is an upper-triangular PL bijection over $B\times[0,1]$, strictly increasing in every spatial coordinate on every fibre, hence a PL flag homeomorphism over $B\times[0,1]$ (\lk{definition.13.2.3}{Definition\nobreakspace 13.2.3\null }, \lk{lemma.13.2.7}{Lemma\nobreakspace 13.2.7\null }).
At $s=0$, $\varrho(0)=0$ gives $\Phi_0=\id_{\R^n\times B}$.
At $s=1$, we have $\Phi_1=\Phi$, which establishes~\lk{section*.2688}{\textup{{\textup  {(ii)}}\null }}.
For every $(x,b)\in[-M,M]^n\times B$, every $1\leq\ell\leq n$, and every $s\in[0,1)$, we have $h_\ell(x_{\geq\ell},b)=x_\ell\in[x_\ell-\varrho(s),x_\ell+\varrho(s)]$, so for every $s\in[0,1]$, $\Phi_s|_{[-M,M]^n\times B}=\id_{[-M,M]^n\times B}$; this establishes~\lk{section*.2687}{\textup{{\textup  {(i)}}\null }}.

\emph{Step~3: $\mathcal E_\nu\in\Past^+\bigl(\FlagR{n}\times\DSt{k}\times(P\times[0,1])\bigr)$.}
The projection $\pr_B\colon\DSt{k}\times(P\times[0,1])\to\DSt{k}\times P$ is a stratified PL map sending every row into a single row.
For every $1\leq\nu\leq r$, Step~1 gives $E_\nu\in\Past^+(\FlagR{n}\times B)$, so pulling back along $\pr_B$ yields $\pr_B^*E_\nu=E_\nu\times[0,1]\in\Past^+\bigl(\FlagR{n}\times\DSt{k}\times(P\times[0,1])\bigr)$ (\lk{section*.1382}{Lemma\nobreakspace 13.3.3\null \nobreakspace\textup{{\textup  {(ii)}}\null }}, \lk{section*.2280}{Theorem\nobreakspace 18.4.2\null \nobreakspace\textup{{\textup  {(ii)}}\null }}).
Since $\widetilde\Phi^{-1}$ is a PL flag homeomorphism over $B\times[0,1]$ (\lk{corollary.13.2.8}{Corollary\nobreakspace 13.2.8\null }), pulling back along $\widetilde\Phi^{-1}$ yields the escape family
\[
  \mathcal E_\nu=(\widetilde\Phi^{-1})^*(E_\nu\times[0,1])=\widetilde\Phi(E_\nu\times[0,1])
  \in\Past^+\bigl(\FlagR{n}\times\DSt{k}\times(P\times[0,1])\bigr)
\]
(\lk{lemma.18.1.15}{Lemma\nobreakspace 18.1.15\null }).
Its slice at $s\in[0,1]$ is $\Phi_s(E_\nu)$, which establishes~\lk{section*.2689}{\textup{{\textup  {(iii)}}\null }}.
\end{proof}

\begin{proposition}[Compact pasting families are finite polyhedral]
\label{prop:ggray-compact-polyhedral}
Let $n,k\geq0$, let $P$ be a parameter polytope (\lk{convention.24.1.1}{Convention\nobreakspace 24.1.1\null }), put $B=\DSt{k}\times P$, and let $E\in\Past(\FlagR{n}\times B)$ (\lk{definition.13.6.2}{Definition\nobreakspace 13.6.2\null }).
Then $E$ is a finite polyhedral partition of $\R^n\times B$ (\lk{definition.24.1.2}{Definition\nobreakspace 24.1.2\null }).
\end{proposition}
\begin{proof}[prf:ggray-compact-polyhedral]
For $n=0$, each row $\Row_j^k$ ($0\leq j\leq k$) is partitioned by the $2^j$ open faces of $\Delta^k$ contained in it and $P$ is partitioned by the relative interiors of its finitely many faces, so the rows $\Row_j^k\times P$ form a finite polyhedral partition of $B$.
Assume $n\geq1$, let $R>0$ be an end radius of $E$, put $R'=R+1$ and $Q=[-R',R']^n$, and let $c=\clamp_Q\colon\R^n\to Q$ (\lk{convention.24.1.1}{Convention\nobreakspace 24.1.1\null }).
Applying translation invariance one coordinate at a time shows that $(x,\beta)$ and $(c(x),\beta)$ lie in the same stratum of $E$ for all $(x,\beta)\in\R^n\times B$.
Choose a triangulation of $\R^n\times B$ compatible with $E$ (\lk{definition.13.2.25}{Definition\nobreakspace 13.2.25\null }, \lk{definition.11.2.5}{Definition\nobreakspace 11.2.5\null }), and take a common refinement with a rectilinear triangulation of $\R^n\times B$ (\lk{section*.1240}{Lemma\nobreakspace 11.1.13\null \nobreakspace\textup{{\textup  {(i)}}\null }}).
This refinement is rectilinear, and every open simplex lies in a single stratum of $E$.
Only finitely many simplices $\sigma$ meet the compact set $Q\times B$.
As $g$ ranges over the $5^n$ products of $(-\infty,-R')$, $\{-R'\}$, $(-R',R')$, $\{R'\}$, and $(R',\infty)$, the clamp $c|_g$ is an affine projection $\pi_g$.
The nonempty sets $\{(x,\beta)\in g\times B:(\pi_g(x),\beta)\in\relint(\sigma)\}$ form a finite partition of $\R^n\times B$ into relatively open convex polyhedra, each contained in a single stratum of $E$.
\end{proof}

\begin{definition}[Leaves and leaf maps of a chart]
\label{def:ggray-leaf-maps}
Let $n\geq0$, let $S$ be a polyhedron, let $a\in\{0,\ldots,n\}$ with $q=n-a$, let $V\subseteq\R^a\times S$ be connected and relatively open, let $L\in\PLStrat$ be compact, and let
\[
  \varphi\colon V\times\Cone(L)\xrightarrow{\;\cong\;}W\subseteq\R^n\times S
\]
be a PL homeomorphism onto an open subset $W$ satisfying $\pr_S\circ\varphi=\pr_S\circ\pr_V$.
For every $c\in\Cone(L)$ and every $\beta\in S$, the \emph{leaf} of $\varphi$ over $(c,\beta)$ is
\[
  \ell^\varphi_{c,\beta}=\bigl\{x\in\R^n:(x,\beta)\in\varphi(V\times\{c\})\bigr\}.
\]
When $\varphi$ is a row chart (\lk{definition.13.2.16}{Definition\nobreakspace 13.2.16\null }), so that $(\last_a,\pr_S)\circ\varphi=\pr_V$, the \emph{leaf map} of $\varphi$ at $c\in\Cone(L)$ is
\[
  F^\varphi_c\colon V\longrightarrow\R^q,
  \qquad
  F^\varphi_c(v,\beta)=\bigl(\varphi((v,\beta),c)\bigr)_{\leq q}
\]
(\lk{convention.24.1.1}{Convention\nobreakspace 24.1.1\null }).
\end{definition}

\begin{definition}[Tame flagged-stratified families]
\label{def:ggray-tame-families}
Let $n,k\geq0$, let $P$ be a parameter polytope (\lk{convention.24.1.1}{Convention\nobreakspace 24.1.1\null }), put $B=\DSt{k}\times P$, and let $\Lambda\geq0$.
A row chart $\varphi\colon V\times\Cone(L)\xrightarrow{\cong}W\subseteq\R^n\times S$ over a row $S$ of $B$ of spatial dimension $a=n-q$ (\lk{definition.13.2.16}{Definition\nobreakspace 13.2.16\null }) has \emph{slopes at most $\Lambda$} if, for every $c\in\Cone(L)$, every $\beta\in S$, and all $x,y\in\ell^\varphi_{c,\beta}$ (\lk{definition.24.1.11}{Definition\nobreakspace 24.1.11\null }),
\[
  \norm{(x-y)_{\leq q}}_\infty\leq\Lambda\norm{(x-y)_{>q}}_\infty.
\]
A flagged-stratified family $X$ of dimension $n$ over $B$ (\lk{definition.13.2.25}{Definition\nobreakspace 13.2.25\null }) is \emph{$\Lambda$-tame} if, for every row $S$ of $B$ and every $e\in\R^n\times S$, the row restriction $X_S$ admits a row chart at $e$ with slopes at most $\Lambda$.
It is \emph{tame} if it is $\Lambda$-tame for some $\Lambda\geq0$.
\end{definition}

\begin{notation}[Tame escape families]
\label{not:ggray-tame-escape-sets}
Let $n\geq1$, $k\geq0$, let $P$ be a parameter polytope (\lk{convention.24.1.1}{Convention\nobreakspace 24.1.1\null }), put $B=\DSt{k}\times P$, and let $\Lambda\geq0$.
Write $\Past_{\mathrm{tame}}^+(\FlagR{n}\times B)\subseteq\Past^+(\FlagR{n}\times B)$ for the subset of tame escape families (\lk{definition.13.6.4}{Definition\nobreakspace 13.6.4\null }, \lk{definition.24.1.12}{Definition\nobreakspace 24.1.12\null }) whose component-refined fibres $i_b^*X$ ($b\in B$) are finite polyhedral partitions of $\R^n$ (\lk{definition.24.1.2}{Definition\nobreakspace 24.1.2\null }), and $\Past_{\mathrm{tame},\Lambda}^+(\FlagR{n}\times B)$ for the subset of $\Lambda$-tame ones.
\end{notation}

\begin{proposition}[Finite polyhedral families are uniformly Lipschitz]
\label{prop:ggray-tame-lipschitz}
Let $n\geq1$, $k\geq0$, let $P\subseteq\R^N$ be a parameter polytope (\lk{convention.24.1.1}{Convention\nobreakspace 24.1.1\null }), and put $B=\DSt{k}\times P\subseteq\R^k\times\R^N$ using the cumulative coordinates $(T_1,\ldots,T_k)$ of \lk{definition.13.4.1}{Definition\nobreakspace 13.4.1\null } on $\DSt{k}$.
Let $E$ be a flagged-stratified family of dimension $n$ over $B$ (\lk{definition.13.2.25}{Definition\nobreakspace 13.2.25\null }) that is a finite polyhedral partition of $\R^n\times B$ (\lk{definition.24.1.2}{Definition\nobreakspace 24.1.2\null }).
Then there exists a constant $M\geq1$ such that for every row $S=\Row_j^k\times P$ ($0\leq j\leq k$), every stratum $T$ of $E_S$ of relative spatial dimension $a=n-q$ ($0\leq q\leq n$), and every $e\in T$, there exists a row chart $\varphi\colon V\times\Cone(L)\xrightarrow{\cong}E_S|_O$ at $e$ (\lk{definition.13.2.16}{Definition\nobreakspace 13.2.16\null }, \lk{section*.1374}{Lemma\nobreakspace 13.2.20\null \nobreakspace\textup{{\textup  {(ii)}}\null }}) with $V\subseteq\R^a\times S$ convex, such that for every $c\in\Cone(L)$ the leaf map $F^\varphi_c\colon V\to\R^q$ (\lk{definition.24.1.11}{Definition\nobreakspace 24.1.11\null }) is jointly $M$-Lipschitz for the sup norm on $\R^a\times\R^k\times\R^N$.
\end{proposition}
\begin{proof}[prf:ggray-tame-lipschitz]
\emph{Step~1: a small row chart at a point with bounded joint slopes.}
Let $S$ be a row of $B$, let $e\in T\in E_S$ with $a=n-q$ the relative spatial dimension of $T$, and let $U\subseteq\R^n\times S$ be an open neighbourhood of $e$.
We construct a row chart $\psi$ at $e$ with image in $U$ and a constant $M_e\geq1$ such that every leaf map of $\psi$ is jointly $M_e$-Lipschitz.

The row $S$ is a nonempty connected PL manifold with boundary, and $E_S$ is a triangulated partition of $\R^n\times S$ (\lk{lemma.13.2.23}{Lemma\nobreakspace 13.2.23\null }) satisfying piecewise open-skeleton submersion (\lk{section*.1380}{Definition\nobreakspace 13.2.25\null \nobreakspace\textup{{\textup  {(iii)}}\null }}).
By \lk{lemma.13.2.20}{Lemma\nobreakspace 13.2.20\null }, there exists a row chart $\varphi\colon V\times\Cone(L)\xrightarrow{\cong}E_S|_O$ at $e$ of spatial dimension $a$.
Put $\pi=(\last_a,\pr_S)\colon\R^n\times S\to\R^a\times S$, and for $\delta,\varepsilon>0$ set
\[
  V_0=B_\infty(\pi(e),\delta)\cap(\R^a\times S),
  \qquad
  K=\overline{V_0}\times\Cone_{\leq\varepsilon}(L).
\]
The row $S$ is convex and relatively open in a compact convex polytope, and $L$ is compact.
Hence, for $\delta$ and $\varepsilon$ small, $V_0$ is convex, $\overline{V_0}\subseteq V$ is a compact convex polytope, and $\varphi(K)\subseteq U$.

Give $K$ and $\R^n\times\R^k\times\R^N$ rectilinear triangulations, where $\Cone_{\leq\varepsilon}(L)$ carries the homogeneous coordinates of a finite triangulation of $L$ (\lk{definition.11.1.28}{Definition\nobreakspace 11.1.28\null }).
By \lk{lemma.11.1.14}{Lemma\nobreakspace 11.1.14\null }, $\varphi|_K$ is affine on every simplex $\sigma$ of a refinement of the triangulation of $K$, which is finite because $K$ is compact.
Let $M_e\geq1$ bound the sup-norm operator norms of the linear parts of the finitely many maps $\varphi|_\sigma$ on the differences $(\Delta p,0)$ of points of $\sigma$ with the same cone coordinate.
For $c\in\Cone_{\leq\varepsilon}(L)$ and $p_0,p_1\in V_0$, the simplices cut the segment from $(p_0,c)$ to $(p_1,c)$ into finitely many subsegments, each contained in one simplex.
Summing over these subsegments gives
\[
  \norm{F^\varphi_c(p_1)-F^\varphi_c(p_0)}_\infty\leq M_e\norm{p_1-p_0}_\infty.
\]
Put $\psi=\varphi\circ(\id_{V_0}\times\operatorname{sh}_\varepsilon)$ with the shrinking map of \lk{lemma.11.2.38}{Lemma\nobreakspace 11.2.38\null } (\lk{section*.1283}{Lemma\nobreakspace 11.2.24\null \nobreakspace\textup{{\textup  {(i)}}\null }}, \lk{section*.1284}{Lemma\nobreakspace 11.2.24\null \nobreakspace\textup{{\textup  {(ii)}}\null }}).
Then $\psi$ is a row chart at $e$ with image in $U$, and for every $c\in\Cone(L)$ its leaf map $F^\psi_c=F^\varphi_{\operatorname{sh}_\varepsilon(c)}|_{V_0}$ is jointly $M_e$-Lipschitz.

\emph{Step~2: homotheties match the faces of an arrangement inside two balls.}
By \lk{lemma.24.1.5}{Lemma\nobreakspace 24.1.5\null }, choose a hyperplane arrangement $G$ in $\R^n\times\R^k\times\R^N$ such that $\R^n\times B$ and every piece of $E$ are unions of faces of $G$.
Every piece of $E$ lies in one row (\lk{section*.1378}{Definition\nobreakspace 13.2.25\null \nobreakspace\textup{{\textup  {(i)}}\null }}), so for every row $S$, the set $\R^n\times S$ and every stratum of $E_S$ are unions of faces of $G$ (\lk{notation.13.2.22}{Notation\nobreakspace 13.2.22\null }).
For a point $z$, let $r_z\in(0,1]$ be the minimum of $1$ and the sup-norm distances from $z$ to the hyperplanes of $G$ not containing $z$, and put $U_z=B_\infty(z,r_z)$.

Let $d$ and $e$ be points of one face $D$ of $G$, and put $\mu=r_e/r_d$ and $\tau(z)=e+\mu(z-d)$.
Then $\tau(U_d)=U_e$, and we show that
\[
  \tau(F\cap U_d)=F\cap U_e
  \qquad\text{for every face }F\text{ of }G.
\]
Let $\ell_h$ be the defining function of $h\in G$.
If $\ell_h(d)=0$, then $\ell_h(e)=0$ and $\ell_h(\tau(z))=\mu\ell_h(z)$.
If $\ell_h(d)\neq0$, then $\ell_h$ has the constant sign $\operatorname{sgn}\ell_h(d)=\operatorname{sgn}\ell_h(e)$ on $U_d\cup U_e$.
Hence $z$ and $\tau(z)$ lie in the same face of $G$ for every $z\in U_d$.

\emph{Step~3: one constant $M_D$ for charts at all points of a face $D\subseteq\R^n\times B$.}
Let $S$ be the row and $T$ the stratum of $E_S$ with $D\subseteq T$, and let $a=n-q$ be the relative spatial dimension of $T$.
Fix $d\in D$, and let $\varphi_D\colon V_D\times\Cone(L_D)\xrightarrow{\cong}E_S|_{O_D}$ be a chart at $d$ as in Step~1 with $O_D\subseteq U_d$ and constant $M_D$.
For $e\in D$, let $\mu$ and $\tau$ be as in Step~2.
By Step~2, $\tau(O_D)$ is an open neighbourhood of $e$ in $\R^n\times S$, and $\tau$ restricts to a stratified PL isomorphism $E_S|_{O_D}\xrightarrow{\cong}E_S|_{\tau(O_D)}$.
Put $\varsigma(p)=\pi(e)+\mu(p-\pi(d))$, so that $\pi\circ\tau=\varsigma\circ\pi$ on $O_D$.
Since $\pi$ is open, $V_e=\varsigma(V_D)=\pi(\tau(O_D))$ is relatively open in $\R^a\times S$, and it is convex.
The map
\[
  \varphi_e\colon V_e\times\Cone(L_D)\xrightarrow{\;\cong\;}E_S|_{\tau(O_D)},
  \qquad
  \varphi_e(p,c)=\tau\bigl(\varphi_D(\varsigma^{-1}(p),c)\bigr),
\]
satisfies $\pi\circ\varphi_e=\pr_{V_e}$ and $\varphi_e(V_e\times\{0\})=\tau(T\cap O_D)=T\cap\tau(O_D)$, so it is a row chart at $e$ (\lk{definition.13.2.16}{Definition\nobreakspace 13.2.16\null }).
Its leaf maps are
\[
  F^{\varphi_e}_c(p)=e_{\leq q}+\mu\bigl(F^{\varphi_D}_c(\varsigma^{-1}(p))-d_{\leq q}\bigr).
\]
The homotheties of the domain and of the codomain scale the sup norm by the same factor $\mu$, so $F^{\varphi_e}_c$ is jointly $M_D$-Lipschitz.
Hence the maximum $M$ of the constants $M_D$ over the finitely many faces $D\subseteq\R^n\times B$ (\lk{lemma.24.1.4}{Lemma\nobreakspace 24.1.4\null }) has the asserted property.
\end{proof}

\begin{corollary}[Compact pasting families are tame]
\label{cor:ggray-compact-tame}
Let $n\geq1$, $k\geq0$, let $P$ be a parameter polytope, and put $B=\DSt{k}\times P$.
Then $\Past(\FlagR{n}\times B)\subseteq\Past_{\mathrm{tame}}^+(\FlagR{n}\times B)$ (\lk{notation.24.1.13}{Notation\nobreakspace 24.1.13\null }).
\end{corollary}
\begin{proof}[prf:ggray-compact-tame]
Let $E\in\Past(\FlagR{n}\times B)$.
Then $E\in\Past^+(\FlagR{n}\times B)$ (\lk{theorem.13.10.4}{Theorem\nobreakspace 13.10.4\null }).
By \lk{proposition.24.1.10}{Proposition\nobreakspace 24.1.10\null }, $E$ is a finite polyhedral partition of $\R^n\times B$, where $B\subseteq\R^k\times\R^N$ is a polytope in the cumulative coordinates of \lk{definition.13.4.1}{Definition\nobreakspace 13.4.1\null }.

\emph{Step~1: every component-refined fibre $i_b^*E$ ($b\in B$) is finite polyhedral.}
By \lk{lemma.24.1.5}{Lemma\nobreakspace 24.1.5\null }, $E$ is refined by a hyperplane arrangement $G=\{\{\ell_h=0\}:h\in G\}$ in $\R^n\times\R^k\times\R^N$.
The pieces of $i_b^*E$ (\lk{definition.11.2.43}{Definition\nobreakspace 11.2.43\null }) are the connected components of the nonempty slices $\{x\in\R^n:(x,b)\in S\}$ ($S\in E$).
Each slice is a union of faces of the arrangement $H_b=\{\{\ell_h(-,b)=0\}:h\in G,\ \ell_h(-,b)\text{ nonconstant}\}$ in $\R^n$.
Every face of $H_b$ is convex, hence connected, so the connected components of each slice are unions of faces of $H_b$.
Thus $H_b$ refines $i_b^*E$, and $i_b^*E$ is finite polyhedral by \lk{lemma.24.1.5}{Lemma\nobreakspace 24.1.5\null }.

\emph{Step~2: $E$ is $M$-tame.}
Let $M\geq1$ be the constant of \lk{proposition.24.1.14}{Proposition\nobreakspace 24.1.14\null }.
For a row $S$ of $B$ and $e\in\R^n\times S$, let $\varphi$ be a row chart of $E_S$ at $e$ whose leaf maps $F^\varphi_c$ (\lk{definition.24.1.11}{Definition\nobreakspace 24.1.11\null }) are jointly $M$-Lipschitz.
For $\beta\in S$, $c\in\Cone(L)$, and two points $x=\pr_{\R^n}(\varphi((v_1,\beta),c))$ and $y=\pr_{\R^n}(\varphi((v_2,\beta),c))$ of $\ell^\varphi_{c,\beta}$, we have $(x-y)_{>q}=v_1-v_2$ and
\[
  \norm{(x-y)_{\leq q}}_\infty=\norm{F^\varphi_c(v_1,\beta)-F^\varphi_c(v_2,\beta)}_\infty\leq M\norm{(x-y)_{>q}}_\infty.
\]
Hence $\varphi$ has slopes at most $M$, so $E$ is $M$-tame and $E\in\Past_{\mathrm{tame}}^+(\FlagR{n}\times B)$.
\end{proof}

The rest of this section shows that fibre products of flagged-stratified families over $B=\DSt{k}\times P$ are conically-PL stratified (\lk{theorem.24.1.23}{Theorem\nobreakspace 24.1.23\null }).

\begin{notation}[Component fibre products]
\label{not:ggray-component-fibre-product}
Let $\pi_i\colon X_i\to Y$ ($i=1,2$) be PL maps of polyhedra and let $\mathcal A_i$ be partitions of $X_i$ into locally polyhedral subsets (\lk{definition.11.1.18}{Definition\nobreakspace 11.1.18\null }).
Write $\mathcal A_1\times_Y\mathcal A_2$ for the partition of $X_1\times_Y X_2$ into the connected components of the nonempty sets $S_1\times_Y S_2$ ($S_i\in\mathcal A_i$).
For a partition $\mathcal A$ of a space $X$ and a subset $O\subseteq X$, $\mathcal A|_O$ is the partition of $O$ into the connected components of the nonempty sets $S\cap O$ ($S\in\mathcal A$), as in \lk{definition.13.2.9}{Definition\nobreakspace 13.2.9\null }.
\end{notation}

\begin{lemma}[Component fibre products commute with restriction, transport, and products]
\label{lem:ggray-fprod-bookkeeping}
Let $\pi_i\colon X_i\to Y$ ($i=1,2$) be PL maps of polyhedra and let $\mathcal A_i$ be partitions of $X_i$ into locally polyhedral subsets (\lk{notation.24.1.16}{Notation\nobreakspace 24.1.16\null }).
\begin{enumerate}[label=\textup{(\roman*)}]
  \item\ilb{item:ggray-fprod-bookkeeping-restriction-component-fibre-products} For locally polyhedral subsets $O_i\subseteq X_i$ and every subset $O\subseteq O_1\times_Y O_2$, $(\mathcal A_1\times_Y\mathcal A_2)|_O=(\mathcal A_1|_{O_1}\times_Y\mathcal A_2|_{O_2})|_O$.
  In particular, for every $y\in Y$, the restriction of $\mathcal A_1\times_Y\mathcal A_2$ to the fibre $\pi_1^{-1}(y)\times\pi_2^{-1}(y)$ is $\mathcal A_1|_{\pi_1^{-1}(y)}\times\mathcal A_2|_{\pi_2^{-1}(y)}$.
  \item\ilb{item:ggray-fprod-bookkeeping-transport-component-fibre-products-isomorphisms} If $\pi'_i\colon X'_i\to Y'$ ($i=1,2$) are PL maps of polyhedra, $h_i\colon X'_i\xrightarrow{\cong}X_i$ and $\eta\colon Y'\xrightarrow{\cong}Y$ are PL homeomorphisms with $\pi_i h_i=\eta\pi'_i$, and $\mathcal A'_i=h_i^*\mathcal A_i$, then $h_1\times h_2$ restricts to a PL homeomorphism $X'_1\times_{Y'}X'_2\xrightarrow{\cong}X_1\times_Y X_2$ carrying $\mathcal A'_1\times_{Y'}\mathcal A'_2$ onto $\mathcal A_1\times_Y\mathcal A_2$.
  \item\ilb{item:ggray-fprod-bookkeeping-product-charts-component-fibre-products} Suppose that $X_i=F_i\times V_i$, $Y=Y_F\times Y_V$, $\pi_i=s_i\times p_i$ for PL maps $s_i\colon F_i\to Y_F$ and $p_i\colon V_i\to Y_V$, and $\mathcal A_i$ is the product of a partition $\mathcal T_i$ of $F_i$ into locally polyhedral subsets with the trivial partition of $V_i$ (\lk{definition.11.2.1}{Definition\nobreakspace 11.2.1\null }).
  Then reordering coordinates identifies $\mathcal A_1\times_Y\mathcal A_2$ with the product of $\mathcal T_1\times_{Y_F}\mathcal T_2$ and the partition of $V_1\times_{Y_V}V_2$ into its connected components.
\end{enumerate}
\end{lemma}
\begin{proof}[prf:ggray-fprod-bookkeeping]
Every locally polyhedral set is locally connected, so its connected components are open in it and locally polyhedral.
Products, finite intersections, and PL preimages of locally polyhedral sets are locally polyhedral (\lk{definition.11.1.18}{Definition\nobreakspace 11.1.18\null }, \lk{lemma.11.1.21}{Lemma\nobreakspace 11.1.21\null }, \lk{lemma.11.1.24}{Lemma\nobreakspace 11.1.24\null }, \lk{proposition.A.11.13}{Proposition\nobreakspace A.11.13\null }).
Hence the pieces of all partitions $\mathcal A_i|_{O_i}$, $\mathcal A'_i$, and $\mathcal A_i$ in the statement are locally polyhedral.

\emph{Components may be taken first.}
Let $A_i\subseteq X_i$ ($i=1,2$) and $O\subseteq X_1\times_Y X_2$ be subsets.
A connected subset of $O\cap(A_1\times_Y A_2)$ projects into one connected component $C_i$ of each $A_i$, and it lies in one connected component of $C_1\times_Y C_2$.
Hence the connected components of $O\cap(A_1\times_Y A_2)$ are the connected components of the sets $O\cap K$, where $K$ runs over the connected components of the sets $C_1\times_Y C_2$ and $C_i$ over those of $A_i$.

\emph{Assertion~\lk{section*.2694}{\textup{{\textup  {(i)}}\null }}.}
By the previous paragraph with $A_i=S_i$ and with $A_i=S_i\cap O_i$, both sides are the partition of $O$ into the connected components of the nonempty sets $O\cap(S_1\times_Y S_2)$ ($S_i\in\mathcal A_i$).
For $O_i=\pi_i^{-1}(y)$ and $O=O_1\times O_2$, these sets are the products $(S_1\cap O_1)\times(S_2\cap O_2)$, whose connected components are the products of the connected components of the factors.

\emph{Assertion~\lk{section*.2695}{\textup{{\textup  {(ii)}}\null }}.}
Injectivity of $\eta$ ensures $\pi_1 h_1(x'_1)=\pi_2 h_2(x'_2)\iff\pi'_1(x'_1)=\pi'_2(x'_2)$, so $h_1\times h_2$ restricts to a PL homeomorphism from $X'_1\times_{Y'}X'_2$ onto $X_1\times_Y X_2$ (\lk{lemma.11.1.23}{Lemma\nobreakspace 11.1.23\null }, \lk{definition.11.1.25}{Definition\nobreakspace 11.1.25\null }) carrying $h_1^{-1}(S_1)\times_{Y'}h_2^{-1}(S_2)$ onto $S_1\times_Y S_2$.
The connected components of the sets $h_1^{-1}(S_1)\times_{Y'}h_2^{-1}(S_2)$ are the pieces of $\mathcal A'_1\times_{Y'}\mathcal A'_2$, since components may be taken first.

\emph{Assertion~\lk{section*.2696}{\textup{{\textup  {(iii)}}\null }}.}
Reordering identifies $(T_1\times V_1)\times_Y(T_2\times V_2)$ with $(T_1\times_{Y_F}T_2)\times(V_1\times_{Y_V}V_2)$ for $T_i\in\mathcal T_i$, and the connected components of this product are the products of the connected components of its two factors.
\end{proof}

\begin{lemma}[Cut cells of linear fibre products form a polyhedral complex]
\label{lem:ggray-fprod-cells}
Let $X_1,X_2,Y$ be polyhedra in real vector spaces, let $\pi_i\colon X_i\to Y$ ($i=1,2$) be restrictions of linear maps, and let $\mathcal A_i$ be partitions of $X_i$ into locally polyhedral subsets (\lk{notation.24.1.16}{Notation\nobreakspace 24.1.16\null }).
For each $i\in\{1,2\}$, let $K_i$ be either a rectilinear triangulation or a finite fan of polyhedral cones of $X_i$ compatible with $\mathcal A_i$.
Then the nonempty cut cells $(\sigma_1\times\sigma_2)\cap(X_1\times_Y X_2)$ ($\sigma_i\in K_i$) form a locally finite polyhedral complex, which is a finite fan when both $K_1$ and $K_2$ are finite fans, and the relative interior of every nonempty cut cell lies in a single set $S_1\times_Y S_2$ ($S_i\in\mathcal A_i$).
\end{lemma}
\begin{proof}[prf:ggray-fprod-cells]
Here $X_1\times_Y X_2=(X_1\times X_2)\cap D$ for the linear subspace $D$ of pairs with equal images.
For $\sigma_i\in K_i$ put $Q=\sigma_1\times\sigma_2$.
Every nonempty face of $Q\cap D$ has the form $G\cap D$ for a face $G$ of $Q$, and $(Q\cap D)\cap(Q'\cap D)=(Q\cap Q')\cap D$, where $Q\cap Q'$ is empty or a common face of $Q$ and $Q'$.
Hence the nonempty cut cells form a polyhedral complex, which is locally finite because $K_1$ and $K_2$ are.
If $K_1$ and $K_2$ are finite fans, the cut cells are finitely many closed convex polyhedral cones and form a finite fan (\lk{definition.11.3.1}{Definition\nobreakspace 11.3.1\null }).

Let $Q\cap D$ be nonempty, let $p\in\relint(Q\cap D)$, and let $G_p$ be the smallest face of $Q$ containing $p$.
For every $u\in Q\cap D$ with $u\neq p$, there exists $\delta>0$ with $p+\delta(p-u)\in Q\cap D$.
Then $p$ lies strictly between $u$ and this point of $Q$, so $u\in G_p$.
Hence $Q\cap D\subseteq G_p$, so $G_p=\tau_1\times\tau_2$ is the smallest face of $Q$ containing $Q\cap D$ and does not depend on $p$.
Let $S_i\in\mathcal A_i$ be the piece containing $\relint(\tau_i)$.
Since $p\in\relint(G_p)$ for every $p\in\relint(Q\cap D)$,
\[
  \relint(Q\cap D)\subseteq\bigl(\relint(\tau_1)\times\relint(\tau_2)\bigr)\cap D\subseteq(S_1\times S_2)\cap D=S_1\times_Y S_2.
\]
\end{proof}

\begin{lemma}[Homogeneous stratifications of cones are fans]
\label{lem:ggray-homogeneous-fan}
Every conically-PL partition $\mathcal N\in\PLStrat$ of a closed polyhedral cone $N\subseteq\R^m$ whose strata are invariant under $x\mapsto tx$ ($t>0$) has finitely many strata and is compatible with a finite fan of simplicial cones with support $N$.
\end{lemma}
\begin{proof}[prf:ggray-homogeneous-fan]
For every stratum $S$ of $\mathcal N$ and every $x\in S$, the points $x/j\in S$ ($j\geq1$) converge to $0$, so $0\in\overline S$.
Local finiteness at $0$ (\lk{section*.1297}{Proposition\nobreakspace 11.2.31\null \nobreakspace\textup{{\textup  {(ii)}}\null }}) then forces finitely many strata.
If $N=\{0\}$ the trivial fan $\{\{0\}\}$ suffices; otherwise set $L=N\cap\{\norm{\cdot}_1=1\}$, a compact polyhedron.
Choose a finite linear triangulation of $L$ compatible with the closed subpolyhedra $\overline S\cap L$ ($S\in\mathcal N$) and with the closed orthants (\lk{proposition.A.11.8}{Proposition\nobreakspace A.11.8\null }).
Because $\norm{\cdot}_1$ is linear on each orthant, each simplex $\tau$ has linearly independent vertices, so the cones $\R_{\geq0}\tau$ together with $\{0\}$ form a finite simplicial fan with support $N$.
By the frontier property (\lk{section*.1297}{Proposition\nobreakspace 11.2.31\null \nobreakspace\textup{{\textup  {(ii)}}\null }}), the stratum of $p\in L$ is the unique minimal stratum whose closure contains $p$, which is constant on $\relint(\tau)$; homogeneity places $\relint(\R_{\geq0}\tau)$ in that same stratum.
\end{proof}

\begin{definition}[Rowwise products]
\label{def:ggray-row-products}
For a morphism $X\to B'$ in $\PLStrat$ and $b'\in B'$, write $X_{b'}=i_{b'}^*X$ for the component-refined fibre along $i_{b'}\colon\{\bullet\}\to B'$, $\bullet\mapsto b'$ (\lk{definition.11.2.43}{Definition\nobreakspace 11.2.43\null }).
Let $k\geq0$, let $P$ be a parameter polytope, put $B=\DSt{k}\times P$ (\lk{convention.24.1.1}{Convention\nobreakspace 24.1.1\null }), and let $p\colon E\to B$ be a morphism in $\PLStrat$ refining the rows of $B$.
\begin{enumerate}[label=\textup{(\roman*)}]
  \item\ilb{item:ggray-row-products-unnormalized} The morphism $p\colon E\to B$ has \emph{rowwise products} if, for every row $S=\Row_j^k\times P$ ($0\leq j\leq k$) of $B$, there exist $F_S\in\PLStrat$ and a stratified PL isomorphism $\Phi_S\colon F_S\times S\xrightarrow{\cong}E|_S$ over $S$.
  \item\ilb{item:ggray-row-products-normalized} The morphism $p\colon E\to B$ has \emph{normalized rowwise products} if, for every row $S$ of $B$ and every $b_0\in S$, the fibre $E_{b_0}$ belongs to $\PLStrat$ and there exists a stratified PL isomorphism $E_{b_0}\times S\xrightarrow{\cong}E|_S$ over $S$ equal to $\id_{E_{b_0}}$ over $b_0$.
\end{enumerate}
\end{definition}

\begin{lemma}[Rowwise products are normalized and stable]
\label{lem:ggray-hc-stability}
Let $k\geq0$, let $P$ be a parameter polytope, put $B=\DSt{k}\times P$ (\lk{convention.24.1.1}{Convention\nobreakspace 24.1.1\null }), and let $p_i\colon E_i\to B$ ($i=1,2$) be morphisms in $\PLStrat$ refining the rows of $B$ that have rowwise products (\lk{definition.24.1.20}{Definition\nobreakspace 24.1.20\null }).
Then:
\begin{enumerate}[label=\textup{(\roman*)}]
  \item\ilb{item:ggray-hc-stability-normalized} Each $p_i\colon E_i\to B$ has normalized rowwise products.
  \item\ilb{item:ggray-hc-stability-row-products-stratified-isomorphisms} For every morphism $p'\colon E'\to B$ in $\PLStrat$ and every stratified PL isomorphism $h\colon E'\xrightarrow{\cong}E_1$ over $B$, $p'\colon E'\to B$ has normalized rowwise products.
  \item\ilb{item:ggray-hc-stability-row-products-component-fibre-products} If the component fibre product $E_1\times_B E_2$ (\lk{notation.24.1.16}{Notation\nobreakspace 24.1.16\null }) belongs to $\PLStrat$, then $E_1\times_B E_2\to B$ has normalized rowwise products.
  \item\ilb{item:ggray-hc-stability-row-products-manifold-products} Let $M$ be a connected PL manifold, possibly with boundary, carrying one stratum.
  Then $p_1\circ\pr_{E_1}\colon E_1\times M\to B$ has normalized rowwise products.
  Moreover, for the map $p_1\times\id_M\colon E_1\times M\to B\times M$, every row $S$ of $B$, and every $(b_0,m_0)\in S\times M$, there exists a stratified PL isomorphism
  \[
    (E_1\times M)_{(b_0,m_0)}\times(S\times M)\xrightarrow{\;\cong\;}(E_1\times M)|_{S\times M}
    \qquad\text{over }S\times M
  \]
  equal to $\id$ over $(b_0,m_0)$.
\end{enumerate}
\end{lemma}
\begin{proof}[prf:ggray-hc-stability]
\emph{Assertion~\lk{section*.2702}{\textup{{\textup  {(i)}}\null }}.}
Fix a row $S$ of $B$, a point $b_0\in S$, and $i\in\{1,2\}$, and let $\Phi_{i,S}\colon F_{i,S}\times S\xrightarrow{\cong}(E_i)|_S$ over $S$ be given by \lk{section*.2700}{Definition\nobreakspace 24.1.20\null \nobreakspace\textup{{\textup  {(i)}}\null }}.
Because $S$ is connected and carries one stratum, the strata of $(E_i)|_S$ are the images $\Phi_{i,S}(C\times S)$ ($C\in F_{i,S}$).
Intersecting with $p_i^{-1}(b_0)$ produces the connected sets $\Phi_{i,S}(C\times\{b_0\})$, which are therefore the strata of $(E_i)_{b_0}$.
Hence $\phi_{i,b_0}:=\Phi_{i,S}(-,b_0)\colon F_{i,S}\xrightarrow{\cong}(E_i)_{b_0}$ is a stratified PL isomorphism, and the composite
\[
  \widetilde\Phi_{i,S}:=\Phi_{i,S}\circ(\phi_{i,b_0}^{-1}\times\id_S)\colon(E_i)_{b_0}\times S\xrightarrow{\;\cong\;}(E_i)|_S
\]
is a stratified PL isomorphism over $S$ equal to $\id_{(E_i)_{b_0}}$ over $b_0$.

\emph{Assertion~\lk{section*.2703}{\textup{{\textup  {(ii)}}\null }}.}
Fix a row $S$ and $b_0\in S$.
Since $p_1\circ h=p'$, restricting $h$ over $b_0$ yields a stratified PL isomorphism $h_{b_0}\colon E'_{b_0}\xrightarrow{\cong}(E_1)_{b_0}$, and restricting over $S$ yields a stratified PL isomorphism $h|_S\colon E'|_S\xrightarrow{\cong}(E_1)|_S$ over $S$.
With $\widetilde\Phi_{1,S}$ from~\lk{section*.2702}{\textup{{\textup  {(i)}}\null }}, the composite $(h|_S)^{-1}\circ\widetilde\Phi_{1,S}\circ(h_{b_0}\times\id_S)\colon E'_{b_0}\times S\xrightarrow{\cong}E'|_S$ is a stratified PL isomorphism over $S$ equal to $\id_{E'_{b_0}}$ over $b_0$.

\emph{Assertion~\lk{section*.2704}{\textup{{\textup  {(iii)}}\null }}.}
Put $G=E_1\times_B E_2$ and fix a row $S$ and $b_0\in S$.
Because each stratum of $E_i$ lies over a single row of $B$, the strata of $G|_S$ are the connected components of the sets $S_1\times_S S_2$ for strata $S_i$ of $(E_i)|_S$ (\lk{notation.24.1.16}{Notation\nobreakspace 24.1.16\null }).
Form the fibre product
\[
  \Phi:=\widetilde\Phi_{1,S}\mathop{\times}_S\widetilde\Phi_{2,S}\colon\bigl((E_1)_{b_0}\times(E_2)_{b_0}\bigr)\times S\xrightarrow{\;\cong\;}(E_1)|_S\mathop{\times}_S(E_2)|_S,
\]
a PL homeomorphism over $S$ equal to $\id$ over $b_0$.
For every $C_1\in(E_1)_{b_0}$ and $C_2\in(E_2)_{b_0}$, put $S_i=\widetilde\Phi_{i,S}(C_i\times S)\in(E_i)|_S$.
Then $\Phi((C_1\times C_2)\times S)=S_1\times_S S_2$.
Since $C_1\times C_2\times S$ is connected, $S_1\times_S S_2$ is connected and is therefore a single stratum of $G|_S$.
Its intersection with the fibre over $b_0$ is the connected set $C_1\times C_2$, so $G_{b_0}=(E_1)_{b_0}\times(E_2)_{b_0}$, and $\Phi$ is a stratified PL isomorphism $G_{b_0}\times S\xrightarrow{\cong}G|_S$ over $S$ equal to $\id_{G_{b_0}}$ over $b_0$.

\emph{Assertion~\lk{section*.2705}{\textup{{\textup  {(iv)}}\null }}.}
Fix a row $S$ and $b_0\in S$.
For $p_1\circ\pr_{E_1}\colon E_1\times M\to B$, we have $(E_1\times M)_{b_0}=(E_1)_{b_0}\times M$ (\lk{section*.1382}{Lemma\nobreakspace 13.3.3\null \nobreakspace\textup{{\textup  {(ii)}}\null }}), and swapping the $M$ and $S$ factors in $\widetilde\Phi_{1,S}\times\id_M$ gives a stratified PL isomorphism $((E_1)_{b_0}\times M)\times S\xrightarrow{\cong}(E_1\times M)|_S$ over $S$ equal to $\id$ over $b_0$.
For $p_1\times\id_M\colon E_1\times M\to B\times M$ and $(b_0,m_0)\in S\times M$, the fibre $(E_1\times M)_{(b_0,m_0)}$ identifies with $(E_1)_{b_0}$, and $\widetilde\Phi_{1,S}\times\id_M\colon(E_1)_{b_0}\times(S\times M)\xrightarrow{\cong}(E_1\times M)|_{S\times M}$ is a stratified PL isomorphism over $S\times M$ equal to $\id$ over $(b_0,m_0)$.
\end{proof}

\begin{lemma}[Escape criterion by rowwise products for finite polyhedral fibres]
\label{lem:ggray-escape-by-row-products}
Let $n,k\geq0$, let $P$ be a parameter polytope, put $B=\DSt{k}\times P$ (\lk{convention.24.1.1}{Convention\nobreakspace 24.1.1\null }), and let $E$ be a flagged-stratified family of dimension $n$ over $B$ (\lk{definition.13.2.25}{Definition\nobreakspace 13.2.25\null }) whose component-refined fibres $E_b$ ($b\in B$) are finite polyhedral partitions of $\R^n$ (\lk{definition.24.1.2}{Definition\nobreakspace 24.1.2\null }).
Then $E\in\Past^+(\FlagR{n}\times B)$ (\lk{definition.13.6.4}{Definition\nobreakspace 13.6.4\null }) if and only if $E\to B$ has normalized rowwise products (\lk{definition.24.1.20}{Definition\nobreakspace 24.1.20\null }).
\end{lemma}
\begin{proof}[prf:ggray-escape-by-row-products]
If $n=0$, then $E$ is the row stratification of $B$, so both conditions hold (\lk{definition.13.6.4}{Definition\nobreakspace 13.6.4\null }, \lk{definition.24.1.20}{Definition\nobreakspace 24.1.20\null }).
Assume $n\geq1$.
For every $b\in B$, the component-refined fibre $E_b=i_b^*E$ is a finite polyhedral flagged-stratified partition of $\FlagR{n}$ (\lk{section*.1550}{Theorem\nobreakspace 13.9.1\null \nobreakspace\textup{{\textup  {(i)}}\null }}), hence flag-compact (\lk{theorem.24.1.8}{Theorem\nobreakspace 24.1.8\null }).
By \lk{theorem.18.2.5}{Theorem\nobreakspace 18.2.5\null }, $E\in\Past^+(\FlagR{n}\times B)$ if and only if $E\to B$ has rowwise products, which by \lk{section*.2702}{Lemma\nobreakspace 24.1.21\null \nobreakspace\textup{{\textup  {(i)}}\null }} is equivalent to having normalized rowwise products.
\end{proof}

\begin{theorem}[Stratified fibre products of flagged-stratified families]
\label{thm:ggray-fprod-families}
Let $k\geq0$, let $P$ be a parameter polytope (\lk{convention.24.1.1}{Convention\nobreakspace 24.1.1\null }), put $B=\DSt{k}\times P$, and let $E_1,E_2$ be flagged-stratified families over $B$ of spatial dimensions $n_1,n_2$ (\lk{definition.13.2.25}{Definition\nobreakspace 13.2.25\null }).
Let $G=E_1\times_B E_2$ (\lk{notation.24.1.16}{Notation\nobreakspace 24.1.16\null }), a partition of $(\R^{n_1}\times B)\times_B(\R^{n_2}\times B)=\R^{n_1+n_2}\times B$.
Then:
\begin{enumerate}[label=\textup{(\roman*)}]
  \item\ilb{item:ggray-fprod-families-fibre-product-substratification} $G$ is a substratification of $\R^{n_1+n_2}\times B$ refining the rows of $B$; in particular, $G\in\PLStrat$.
  \item\ilb{item:ggray-fprod-families-rowwise-local-triviality-fibre-product} For every row $S$ of $B$, $G_S=(E_1)_S\times_S(E_2)_S$, and $\pr_B\colon G_S\to S$ is locally stratified PL trivial.
  \item\ilb{item:ggray-fprod-families-local-charts-fibre-product-strata} At every $e=(x,y,\beta)\in G_S$ with $(x,\beta)\in T_1\subseteq(E_1)_S$ of relative spatial dimension $i$ and $(y,\beta)\in T_2\subseteq(E_2)_S$ of relative spatial dimension $j$, there exist an open neighbourhood $O$ of $e$ in $G_S$, open boxes $D_1\subseteq\R^i$, $D_2\subseteq\R^j$, a convex relatively open neighbourhood $U\subseteq S$ of $\beta$, compact $L_1,L_2\in\PLStrat$, and a stratified PL isomorphism
  \[
    \Phi\colon(D_1\times D_2\times U)\times\Cone(L_1)\times\Cone(L_2)\xrightarrow{\;\cong\;}G_S|_O,
    \qquad (\last_i x,\last_j y,\pr_B)\circ\Phi=\pr_{D_1\times D_2\times U},
  \]
  carrying $(D_1\times D_2\times U)\times\{(0,0)\}$ onto $(T_1\times_S T_2)\cap O$.
\end{enumerate}
\end{theorem}
\begin{proof}[prf:ggray-fprod-families]
If $n_1=0$ or $n_2=0$, then one factor is the row partition of $B$, $G$ equals the other factor, and~\lk{section*.2708}{\textup{{\textup  {(i)}}\null }}--\lk{section*.2710}{\textup{{\textup  {(iii)}}\null }} are properties of that factor (\lk{corollary.13.4.44}{Corollary\nobreakspace 13.4.44\null }, \lk{proposition.13.4.48}{Proposition\nobreakspace 13.4.48\null }).
Assume $n_1,n_2\geq1$.

\emph{Assertions~\lk{section*.2710}{\textup{{\textup  {(iii)}}\null }} and~\lk{section*.2709}{\textup{{\textup  {(ii)}}\null }}.}
By \lk{corollary.13.4.44}{Corollary\nobreakspace 13.4.44\null } and \lk{lemma.13.2.17}{Lemma\nobreakspace 13.2.17\null }, choose row charts at $(x,\beta)$ and $(y,\beta)$,
\[
  \varphi_r\colon V_r^\circ\times\Cone(L_r)
  \xrightarrow{\;\cong\;}(E_r)_S|_{O_r^\circ}
  \qquad(r=1,2),
\]
over $(\last_{i_r},\pr_B)$, where $i_1=i$ and $i_2=j$.
Shrink inside the convex row $S$ to a common convex relatively open neighbourhood $U\ni\beta$ and open boxes $D_r\subseteq\R^{i_r}$ with $V_r=D_r\times U\subseteq V_r^\circ$, and put $O_r=\varphi_r(V_r\times\Cone(L_r))$.
Then $V_1\times_S V_2=D_1\times D_2\times U$ is connected.
The strata of $\Cone(L_r)$ are connected, so \lk{lemma.24.1.17}{Lemma\nobreakspace 24.1.17\null }\lk{section*.2694}{\textup{{\textup  {(i)}}\null }}--\lk{section*.2696}{\textup{{\textup  {(iii)}}\null }} applied over $S$ gives
\[
  \Phi\colon(D_1\times D_2\times U)\times\Cone(L_1)\times\Cone(L_2)
  \xrightarrow{\;\cong\;}G_S|_O,
  \qquad O=O_1\times_S O_2.
\]
It carries the zero section onto $(T_1\times_S T_2)\cap O$.
Each set $T_1\times_B T_2$ lies over a single row, so $G_S=(E_1)_S\times_S(E_2)_S$, and the charts of~\lk{section*.2710}{\textup{{\textup  {(iii)}}\null }} with \lk{proposition.11.4.3}{Proposition\nobreakspace 11.4.3\null } give local stratified PL triviality of $\pr_B\colon G_S\to S$.

\emph{Assertion~\lk{section*.2708}{\textup{{\textup  {(i)}}\null }}.}
Subdivide compatible triangulations of $E_1$ and $E_2$ to rectilinear triangulations, apply \lk{lemma.24.1.18}{Lemma\nobreakspace 24.1.18\null }, and subdivide the resulting compact cut cells into simplices (\lk{proposition.A.11.13}{Proposition\nobreakspace A.11.13\null }).
This yields a locally finite triangulation of $\R^{n_1+n_2}\times B$ on whose open simplices the label pair $(T_1,T_2)$ is constant.
By \lk{lemma.11.3.11}{Lemma\nobreakspace 11.3.11\null }, it suffices to exhibit for every $e=(x,y,\beta)\in\R^{n_1+n_2}\times B$ an open neighbourhood $O$ with $G|_O\in\PLStrat$, denoted $(\ast)_e$.
For $k=0$ there is one row, and~\lk{section*.2710}{\textup{{\textup  {(iii)}}\null }} together with \lk{proposition.11.4.3}{Proposition\nobreakspace 11.4.3\null } gives $(\ast)_e$; assume $k\geq1$.
Let $\beta\in\Row_r^k\times P$, with $0\leq r\leq k$, and let $a_1,a_2$ be the relative spatial dimensions of the strata of $(x,\beta)$ and $(y,\beta)$.
Set
\[
  \delta(e)=k-r,
  \qquad c(e)=(n_1-a_1)+(n_2-a_2).
\]
We prove $(\ast)_e$ by lexicographic induction on $(\delta(e),c(e))$.

\emph{Step~1: near $e$, $G$ is a product $(G_0|_{O_0})\times V$ of a homogeneous cone model with a convex set.}
By \lk{lemma.13.4.7}{Lemma\nobreakspace 13.4.7\null } and \lk{lemma.13.4.8}{Lemma\nobreakspace 13.4.8\null }, an open neighbourhood of $\beta$ in $B$ identifies affinely and stratified PL isomorphically with an open neighbourhood of a zero-row point in $\DCone_{k'}\times P'$ ($k'=k-r$, $P'=P\times P_{\mathrm{row}}$), sending row $h$ to row $h-r$ and carrying $E_1,E_2$ to coordinate-flag row germs $E'_1,E'_2$ (\lk{definition.13.4.5}{Definition\nobreakspace 13.4.5\null }) with unchanged relative dimensions and $G$ to $G'=E'_1\times_{\DCone_{k'}\times P'}E'_2$ (\lk{lemma.24.1.17}{Lemma\nobreakspace 24.1.17\null }\lk{section*.2694}{\textup{{\textup  {(i)}}\null }}--\lk{section*.2695}{\textup{{\textup  {(ii)}}\null }}).
Apply \lk{theorem.13.4.39}{Theorem\nobreakspace 13.4.39\null } to $E'_1,E'_2$ at the images $e'_1,e'_2$, with $q_s=n_s-a_s$.
For $s=1,2$, this gives positively homogeneous stratifications $\mathcal N_s\in\PLStrat$ on $N_s=\R^{q_s}\times\DCone_{k'}$, open neighbourhoods $F_s\subseteq N_s$ of $0$, and convex relatively open neighbourhoods $V_s\subseteq\R^{a_s}\times P'$.
They yield stratified PL isomorphisms over $V_s$,
\begin{equations*}[c]
  H_s\colon\mathcal N_s|_{F_s}\times V_s\xrightarrow{\;\cong\;}E'_s|_{W_s},\\
  \pr_{\DCone_{k'}}\circ H_s=\pr_{\DCone_{k'}}\circ\pr_{F_s},
  \qquad H_s(0,v_{0,s})=e'_s.
\end{equations*}
Three properties hold for $\mathcal N_s$:
\begin{enumerate}[label=\textup{(\arabic*)}]
  \item The stratum of $0$ is $\{0\}$, and $H_s(\{0\}\times V_s)$ is the intersection of $W_s$ with the stratum of $e'_s$ (\lk{section*.1458}{Theorem\nobreakspace 13.4.39\null \nobreakspace\textup{{\textup  {(ii)}}\null }}).
  \item Every nonzero $f\in\R^{q_s}\times\{0\}$ lies in a stratum containing the open ray $\R_{>0}f$.
  Hence, for $f'\in F_s\cap\R_{>0}f$, the point $H_s(f',v)$ lies over row $0$ in a stratum of relative spatial dimension at least $a_s+1$.
  \item $H_s$ preserves the row index of $\DCone_{k'}$.
\end{enumerate}
Set $G_0=\mathcal N_1\times_{\DCone_{k'}}\mathcal N_2$ on the closed polyhedral cone $N_1\times_{\DCone_{k'}}N_2$, and put
\[
  O_0=F_1\times_{\DCone_{k'}}F_2,
  \qquad V=V_1\times_{P'}V_2.
\]
The set $V$ is convex and relatively open in $\R^{a_1+a_2}\times P'$; write $m=\dim V$.
By \lk{lemma.24.1.17}{Lemma\nobreakspace 24.1.17\null }\lk{section*.2694}{\textup{{\textup  {(i)}}\null }}--\lk{section*.2696}{\textup{{\textup  {(iii)}}\null }}, the product $H_1\times H_2$ induces a PL isomorphism of partitions
\[
  \Phi\colon(G_0|_{O_0})\times V\xrightarrow{\;\cong\;}G'|_W
\]
onto an open neighbourhood $W$ of the image of $e$.

\emph{Step~2: $G_0\in\PLStrat$, hence $(\ast)_e$.}
By \lk{lemma.24.1.18}{Lemma\nobreakspace 24.1.18\null } and \lk{lemma.24.1.19}{Lemma\nobreakspace 24.1.19\null }, $G_0$ is compatible with a finite polyhedral fan, and $\{0\}$ is a separate label locus by~\textup{(1)}.
Its strata are invariant under positive scaling, since for every $z$ the path $s\mapsto sz$ ($s>0$) stays in one label locus.

Fix a nonzero $z=(w_1,w_2,\theta)\in N_1\times_{\DCone_{k'}}N_2$.
Choose $\lambda>0$ with $\lambda z\in O_0$ and $v^*\in\relint(V)$, and identify the affine hull of $V$ with $\R^m$ by an affine isomorphism sending $v^*$ to $0$.
Let $\hat e\in\R^{n_1+n_2}\times B$ correspond to $\Phi(\lambda z,v^*)$.
The induction index decreases in either case:
\begin{enumerate}[label=\textup{(\arabic*)}]
  \item If $\theta\neq0$, property~\textup{(3)} gives $\delta(\hat e)<\delta(e)$.
  \item If $\theta=0$, some $w_s\neq0$, so property~\textup{(2)} gives
  \[
    \delta(\hat e)=\delta(e),\qquad c(\hat e)<c(e).
  \]
\end{enumerate}
By induction, $(\ast)_{\hat e}$ holds.
Transporting through Step~1, $\Phi$, and multiplication by $\lambda^{-1}$ (\lk{section*.1383}{Lemma\nobreakspace 13.3.3\null \nobreakspace\textup{{\textup  {(iii)}}\null }}, \lk{lemma.11.2.36}{Lemma\nobreakspace 11.2.36\null }) yields a basic conical chart for the local component partition of $\R^m\times G_0$ at $(0,z)$.
Applying \lk{lemma.11.3.13}{Lemma\nobreakspace 11.3.13\null } with $\rho=\norm{\cdot}_1$ produces a compact $L\in\PLStrat$ with $G_0\simeq_{\PL}\Cone(L)$, so $G_0\in\PLStrat$ (\lk{lemma.11.2.38}{Lemma\nobreakspace 11.2.38\null }).
Hence $(G_0|_{O_0})\times V\in\PLStrat$ (\lk{lemma.11.2.36}{Lemma\nobreakspace 11.2.36\null }, \lk{lemma.11.2.40}{Lemma\nobreakspace 11.2.40\null }, \lk{proposition.11.4.3}{Proposition\nobreakspace 11.4.3\null }).
Transporting back via $\Phi$ and Step~1 proves $(\ast)_e$.
Since every piece of $G$ is connected and lies over one row, this establishes~\lk{section*.2708}{\textup{{\textup  {(i)}}\null }}.
\end{proof}

\section{Alternating diagrams and flag-positive linear maps}\label{sec:ggray-alternating-tp}

For every flag-positive linear map $A$ (\lk{definition.24.2.3}{Definition\nobreakspace 24.2.3\null }), $A^{-1}$ carries alternating escape families to tame escape families (\lk{theorem.24.2.16}{Theorem\nobreakspace 24.2.16\null }). Flag-positivity is positivity of all initial-column minors (\lk{proposition.24.2.17}{Proposition\nobreakspace 24.2.17\null }), and the Pascal matrix $\Pasc_n$ is flag-positive (\lk{lemma.24.2.21}{Lemma\nobreakspace 24.2.21\null }).
The reversed fibre product makes alternating escape families a strict graded monoid (\lk{proposition.24.2.27}{Proposition\nobreakspace 24.2.27\null }).
A single QR frame sequence built from the Pascal matrix $\Pasc_n$ exhausts tame escape families (\lk{proposition.24.2.38}{Proposition\nobreakspace 24.2.38\null }) and proves that every $A^{-1}\colon\Past_{\mathrm{alt}}^+(\R^n)_k\to\Past_{\mathrm{tame}}^+(\FlagR{n})_k$ is a weak homotopy equivalence independent of $A$ up to homotopy natural in $k$ (\lk{theorem.24.2.41}{Theorem\nobreakspace 24.2.41\null }).

\begin{example}[Shearing the cartesian product of two $1$-globes]
\label{ex:ggray-shear-of-globes}
The cartesian product $Z=\GlobeR{1}{1}\times\GlobeR{1}{1}$ is the partition of $\R^2$ by the signs of the coordinates $(z_1,z_2)$.
On each open ray of $\{z_2=0\}$ the trailing coordinate $z_2$ is constant, so $Z$ fails piecewise open-skeleton submersion for $d=1$ (\lk{definition.13.2.19}{Definition\nobreakspace 13.2.19\null }) and is not flagged-stratified (\lk{definition.13.2.25}{Definition\nobreakspace 13.2.25\null }).

For $c>0$, the shear $A=\bigl(\begin{smallmatrix}1&0\\ c&1\end{smallmatrix}\bigr)$ has inverse $A^{-1}(z_1,z_2)=(z_1,z_2-cz_1)$.
Two distinct points with the same value of $z_2-cz_1$ differ by a vector $(u,cu)$ with $u\neq0$, whose upper sign variation is $0$.
Thus $\last_1\circ A^{-1}$ is injective on every $1$-alternating subset (\lk{definition.24.2.2}{Definition\nobreakspace 24.2.2\null }).
The map $A^{-1}$ is injective, every $2$-alternating subset of $\R^2$ has at most one point, and the leading principal minors of $A$ are $1$.
Hence $A\in L_2^{>0}$ (\lk{definition.24.2.3}{Definition\nobreakspace 24.2.3\null }).

The globe $\GlobeR{1}{1}$ is an alternating escape diagram (\lk{lemma.24.2.28}{Lemma\nobreakspace 24.2.28\null }), hence so is $Z$ (\lk{section*.2747}{Proposition\nobreakspace 24.2.27\null \nobreakspace\textup{{\textup  {(i)}}\null }}), and $E=A^{-1}Z$ is a tame escape diagram (\lk{theorem.24.2.16}{Theorem\nobreakspace 24.2.16\null }).
The map $A^{-1}$ sends $\{z_1=0\}$ to $\{x_1=0\}$ and $\{z_2=0\}$ to $\{x_2=-cx_1\}$, and both images project bijectively onto the $x_2$-axis (\lk{figure.24.1}{Figure\nobreakspace 24.1\null }).
The second line meets $\{x_1>R\}$ for every $R>0$, so $E$ has no end radius and is not compact (\lk{definition.13.6.2}{Definition\nobreakspace 13.6.2\null }).
A PL flag isotopy carries $E$ through escape diagrams to a compact pasting diagram $Y$ (\lk{proposition.24.1.9}{Proposition\nobreakspace 24.1.9\null }).
The origin lies in the closure of every stratum of $E$, so $Y$ is a geometric $2$-atom (\lk{definition.14.7.2}{Definition\nobreakspace 14.7.2\null }).

Place the first factor $f$ in $z_2$ and the second factor $g$ in $z_1$.
In increasing $x_1$, the line $\{x_2=t\}$ meets $g$ at $x_1=0$ before $f$ at $x_1=-t/c$ when $t<0$, and after it when $t>0$.
Flag homeomorphisms preserve this order, so $Y$ represents a lax $2$-cell
\[
  (f\otimes 1)\circ(0\otimes g)\Longrightarrow(1\otimes g)\circ(f\otimes 0)
\]
under the orientation convention of \lk{convention.13.7.1}{Convention\nobreakspace 13.7.1\null }, \lk{proposition.16.1.11}{Proposition\nobreakspace 16.1.11\null }, and \lk{proposition.16.1.12}{Proposition\nobreakspace 16.1.12\null }.
This is the lax Gray square in the Steiner orientation (\lk{proposition.4.3.13}{Proposition\nobreakspace 4.3.13\null }).
\end{example}

\begin{figure}[ht]
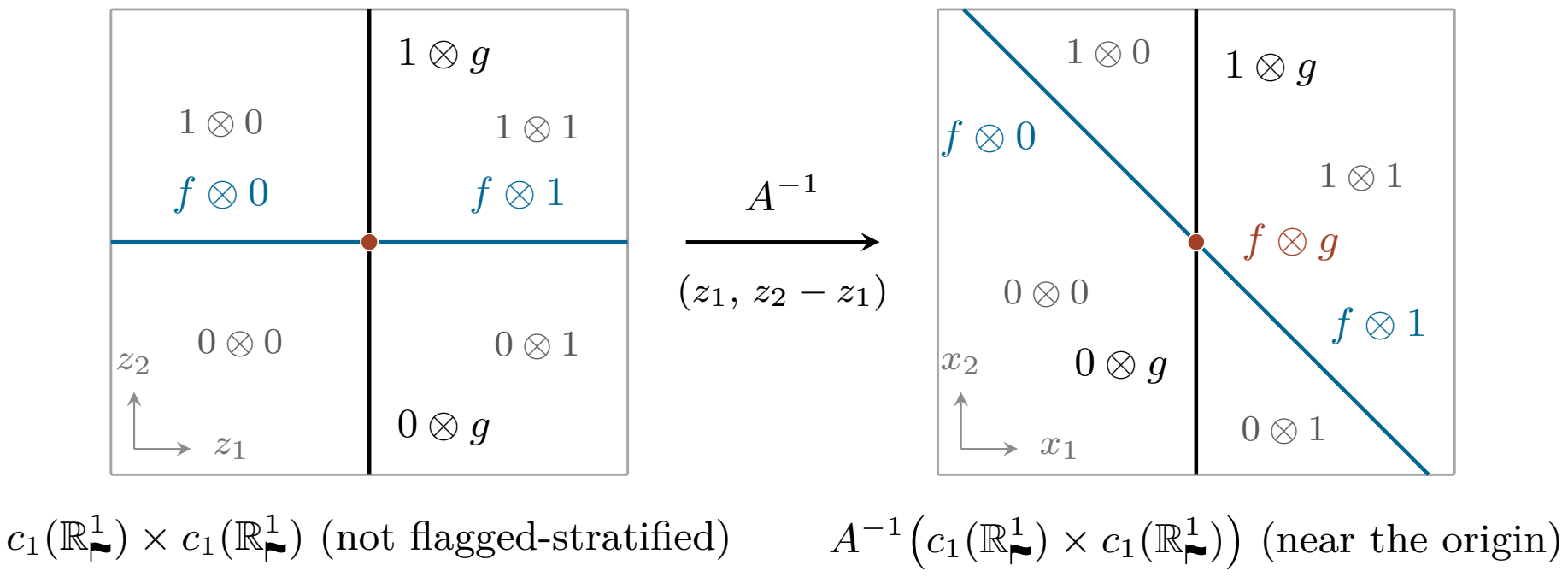

\centering
\dg{200}{350.29561pt}{127.35431pt}{0.0pt}
\caption{The inverse of the flag-positive shear $A=\bigl(\begin{smallmatrix}1&0\\1&1\end{smallmatrix}\bigr)\in L_2^{>0}$ carries the cartesian cross $\GlobeR{1}{1}\times\GlobeR{1}{1}$, which is not flagged-stratified, onto a flagged-stratified partition of $\FlagR{2}$, shown near the origin.
Its compactification is the lax $2$-cell $f\otimes g\colon(f\otimes 1)\circ(0\otimes g)\Rightarrow(1\otimes g)\circ(f\otimes 0)$.}
\label{fig:ggray-2d-shear}
\end{figure}

\begin{definition}[Sign variation]
\label{def:ggray-sign-variation}
Let $n\geq0$.
For $v\in\R^n$, a \emph{sign completion} of $v$ is a vector $s\in\{\pm1\}^n$ with $s_i v_i\geq0$ for all $1\leq i\leq n$.
The \emph{upper sign variation} $\overline{\operatorname{var}}(v)$ is the maximum, and the \emph{lower sign variation} $\operatorname{var}(v)$ is the minimum, of $\#\{1\leq i<n:s_i\neq s_{i+1}\}$ over all sign completions $s$ of $v$.
In particular, $\operatorname{var}(0)=0$ and $\overline{\operatorname{var}}(0)=\max(0,n-1)$.
For $0\leq q\leq n$, a subset $Q\subseteq\R^n$ is \emph{$q$-alternating} if $\overline{\operatorname{var}}(x-x')\geq q$ for all distinct $x,x'\in Q$.
\end{definition}

\begin{definition}[Flag-positive linear maps]
\label{def:ggray-totally-positive}
Let $n\geq0$.
An invertible linear map $A\colon\FlagR{n}\to\R^n$ is \emph{flag-positive} if the following hold:
\begin{enumerate}[label=\textup{(\roman*)}]
  \item For every $0\leq q\leq n$, $\last_{n-q}\circ A^{-1}$ (\lk{notation.13.2.1}{Notation\nobreakspace 13.2.1\null }) is injective on every $q$-alternating subset of $\R^n$.
  \item For every $1\leq q\leq n$, the leading principal minor $\det A[1,\ldots,q;\,1,\ldots,q]$ is positive.
\end{enumerate}
Write $\mathrm{GL}^{>0}(\FlagR{n},\R^n)$ for these maps and $L_n^{>0}$ for their lower unitriangular part.
\end{definition}

\begin{definition}[Alternating escape families]
\label{def:ggray-alternating-families}
Let $n,k\geq0$, let $P$ be a parameter polytope, and put $B=\DSt{k}\times P$.
An \emph{alternating family} of dimension $n$ over $B$ is a substratification $Z$ of $\R^n\times B$ (\lk{definition.13.2.11}{Definition\nobreakspace 13.2.11\null }) such that, for every row $S$ of $B$, every stratum $T$ of $Z_S=Z|_{\R^n\times S}$, and every $e\in T$, there exist $i\in\{0,\ldots,n\}$, an open neighbourhood $O$ of $e$ in $Z_S$, a connected relatively open $V\subseteq\R^i\times S$, a compact $L\in\PLStrat$, and a stratified PL isomorphism
\[
  \varphi\colon V\times\Cone(L)\xrightarrow{\;\cong\;}Z_S|_O,
  \qquad \pr_S\circ\varphi=\pr_S\circ\pr_V,
\]
carrying $V\times\{0\}$ onto $T\cap O$ (an \emph{alternating chart} at $e$), such that for every $c\in\Cone(L)$ and $\beta\in S$ the leaf $\ell^\varphi_{c,\beta}$ (\lk{definition.24.1.11}{Definition\nobreakspace 24.1.11\null }) is $(n-i)$-alternating (\lk{definition.24.2.2}{Definition\nobreakspace 24.2.2\null }).
For $n\geq1$, an \emph{alternating escape family} over $B$ is an alternating family $Z$ over $B$ such that:
\begin{enumerate}[label=\textup{(\roman*)}]
  \item\ilb{item:ggray-alternating-families-finite-polyhedral-fibres} for every $\beta\in B$, the component-refined fibre $Z_\beta$ is a finite polyhedral partition of $\R^n$ (\lk{definition.24.1.2}{Definition\nobreakspace 24.1.2\null });
  \item\ilb{item:ggray-alternating-families-row-products} the projection $Z\to B$ has normalized rowwise products (\lk{definition.24.1.20}{Definition\nobreakspace 24.1.20\null }).
\end{enumerate}
Write $\Past_{\mathrm{alt}}^+(\R^n\times B)$ for the set of alternating escape families of dimension $n$ over $B$.
\end{definition}

The word ``escape'' in \lk{definition.24.2.4}{Definition\nobreakspace 24.2.4\null } is justified by \lk{theorem.24.2.16}{Theorem\nobreakspace 24.2.16\null }, which shows that for every flag-positive linear map $A\in\mathrm{GL}^{>0}(\FlagR{n},\R^n)$, an alternating family with finite polyhedral fibres lies in $\Past_{\mathrm{alt}}^+(\R^n\times B)$ if and only if $A^{-1}Z\in\Past_{\mathrm{tame}}^+(\FlagR{n}\times B)$.
The definition of $\Past_{\mathrm{alt}}^+(\R^n\times B)$ itself involves the coordinate order of $\R^n$ but no flag and no matrix.

\begin{remark}[Dimension of an alternating chart]
\label{rem:ggray-alternating-index}
For an alternating chart at a stratum $T$ over a row $S$, the index $i$ of \lk{definition.24.2.4}{Definition\nobreakspace 24.2.4\null } satisfies $i=\dim T-\dim S$.
Indeed, the chart maps $V\times\{0\}$ homeomorphically onto the open subset $T\cap O$ of $T$, and $\dim V=i+\dim S$.
\end{remark}

\begin{lemma}[Alternating families of dimension zero]
\label{lem:ggray-dimension-zero}
Let $k\geq0$, let $P$ be a parameter polytope, and put $B=\DSt{k}\times P$.
The row stratification $\GlobeR{0}{0}\times B$ of $B$ is the only alternating family of dimension $0$ over $B$ (\lk{definition.24.2.4}{Definition\nobreakspace 24.2.4\null }), and it is a $0$-tame flagged-stratified family (\lk{definition.24.1.12}{Definition\nobreakspace 24.1.12\null }).
Its alternating charts are row charts with slopes at most $0$, whose leaves have at most one point (\lk{definition.24.1.11}{Definition\nobreakspace 24.1.11\null }).
\end{lemma}
\begin{proof}[prf:ggray-dimension-zero]
Let $Z$ be an alternating family of dimension $0$ over $B$, let $S$ be a row of $B$, and let $\varphi\colon V\times\Cone(L)\xrightarrow{\cong}Z_S|_O$ be an alternating chart at a point of a stratum $T$ of $Z_S$.
Then $V\subseteq\R^0\times S=S$ and $\varphi(\beta,c)=\beta$, so injectivity of $\varphi$ gives $\Cone(L)=\{0\}$ and $O=V=T\cap O$.
Hence every stratum of $Z_S$ is open in the connected space $S$, so $Z_S=\{S\}$ and $Z=\GlobeR{0}{0}\times B$.
Moreover, $\varphi$ is the identity of $V$, which is a row chart of spatial dimension $0$ (\lk{definition.13.2.16}{Definition\nobreakspace 13.2.16\null }), and its leaf over $\beta\in S$ is $\{0\}$ if $\beta\in V$ and empty otherwise.

Conversely, the identity of each row $S$ is both an alternating chart and a row chart with slopes at most $0$ at every point of $S$.
Hence $\GlobeR{0}{0}\times B$ is an alternating family and a $0$-tame flagged-stratified family (\lk{corollary.13.4.44}{Corollary\nobreakspace 13.4.44\null }).
\end{proof}

\begin{convention}[Dimension zero and empty blocks]
\label{conv:ggray-dimension-zero}
Let $k\geq0$, let $P$ be a parameter polytope, put $B=\DSt{k}\times P$, and let $\Lambda\geq0$.
\begin{enumerate}[label=\textup{(\arabic*)}]
  \item\ilb{item:ggray-dimension-zero-families} In dimension $n=0$, put
  \[
    \Past_{\mathrm{tame}}^+(\FlagR{0}\times B)=\Past_{\mathrm{tame},\Lambda}^+(\FlagR{0}\times B)=\Past_{\mathrm{alt}}^+(\R^0\times B)=\{\GlobeR{0}{0}\times B\},
  \]
  where $\GlobeR{0}{0}\times B$ is the row stratification of $B$ (\lk{notation.24.1.13}{Notation\nobreakspace 24.1.13\null }, \lk{definition.24.2.4}{Definition\nobreakspace 24.2.4\null }).
  It is the only alternating family of dimension $0$ over $B$, and its alternating charts are row charts with slopes at most $0$, whose leaves have at most one point (\lk{lemma.24.2.6}{Lemma\nobreakspace 24.2.6\null }).
  \item\ilb{item:ggray-dimension-zero-matrices} In dimension $n=0$, we put $\mathrm{GL}_0(\R)=\mathrm{GL}^{>0}(\FlagR{0},\R^0)=L_0^{>0}=\mathrm{Up}_0^{>0}=D_0^{>0}=\mathrm{GL}_0^{>0}=\{\id_{\R^0}\}$.
  When a block matrix has a block of height or width $0$, that block is omitted, so $\bigl(\begin{smallmatrix}\id_0 & * \\ 0 & \id_m\end{smallmatrix}\bigr)=\id_{\R^m}$ and $\bigl(\begin{smallmatrix}\id_m & * \\ 0 & \id_0\end{smallmatrix}\bigr)=\id_{\R^m}$.
\end{enumerate}
\end{convention}

\begin{notation}[Matrix groups, elementary factors, and linear actions]
\label{not:ggray-matrix-groups}
Let $n\geq0$.
Write $\mathbf E_{p,q}$ for the $n\times n$ matrix unit with $\mathbf E_{p,q}e_q=e_p$.
Write:
\begin{itemize}
  \item $D_n^{>0}\subseteq\mathrm{GL}_n(\R)$ for the group of diagonal matrices with positive diagonal entries, and for $\rho\in(0,1)$, $D_\rho=\diag(\rho,\rho^2,\ldots,\rho^n)\in D_n^{>0}$ (with $D_\rho=\id_{\R^0}$ when $n=0$);
  \item $\mathrm{Up}_n^{>0}\subseteq\mathrm{GL}_n(\R)$ for the group of upper triangular matrices with positive diagonal entries;
  \item $\mathrm{GL}_n^{>0}\subseteq\mathrm{GL}_n(\R)$ for the open subsemigroup of \emph{totally positive matrices} (all minors of all orders strictly positive).
\end{itemize}
For $n\geq1$, an \emph{elementary factor} is a matrix $\id-c\mathbf E_{i+1,i}$ or $\id-c\mathbf E_{i,i+1}$ ($1\leq i<n$, $c\geq0$), or a matrix $\diag(\delta_1,\ldots,\delta_n)\in D_n^{>0}$.
For a polyhedron $B$, a linear automorphism $A\in\mathrm{GL}_n(\R)$ acts on partitions $X$ of $\R^n\times B$ by $A(X)=\{(A\times\id_B)(S):S\in X\}$.
If every piece of $X$ is connected, then $A(X)=(A^{-1}\times\id_B)^*X$ (\lk{definition.13.2.9}{Definition\nobreakspace 13.2.9\null }).
\end{notation}

\begin{lemma}[Totally positive bounds on sign variation]
\label{lem:ggray-variation-basics}
Let $n\geq0$ (\lk{definition.24.2.2}{Definition\nobreakspace 24.2.2\null }).
\begin{enumerate}[label=\textup{(\roman*)}]
  \item\ilb{item:ggray-variation-basics-totally-positive-subspaces}
  If $1\leq m\leq n$ and $M$ is an $n\times m$ matrix all of whose $m\times m$ minors are strictly positive, then $\overline{\operatorname{var}}(h)\leq m-1$ for every nonzero $h\in\operatorname{col}(M)$.
  \item\ilb{item:ggray-variation-basics-annihilators-openness}
  If $0\leq q\leq n$ and $K$ is a $q\times n$ matrix all of whose $q\times q$ minors are strictly positive, then $\operatorname{var}(w)\geq q$ for every nonzero $w\in\ker K$.
\end{enumerate}
\end{lemma}
\begin{proof}[prf:ggray-variation-basics]
Assertion~\lk{section*.2717}{\textup{{\textup  {(i)}}\null }} is the forward implication of \lk{proposition.A.13.1}{Proposition\nobreakspace A.13.1\null }.
For assertion~\lk{section*.2718}{\textup{{\textup  {(ii)}}\null }}, the cases $q=0$ and $q=n$ are immediate, so suppose $0<q<n$.
The row space $V$ of $K$ has positive Pl\"ucker coordinates and $V^\perp=\ker K$.
By \lk{lemma.A.13.3}{Lemma\nobreakspace A.13.3\null }, $\operatorname{alt}(V^\perp)$ has positive Pl\"ucker coordinates.
The strict Gantmakher--Krein criterion gives $\overline{\operatorname{var}}(\operatorname{alt}w)\leq n-q-1$ for every nonzero $w\in\ker K$.
The sign-alternation identity now gives the claimed lower bound.
\end{proof}

\begin{lemma}[Semicontinuity of sign variation]
\label{lem:ggray-lower-variation-open}
Let $n\geq0$ and $0\leq q\leq n$ (\lk{definition.24.2.2}{Definition\nobreakspace 24.2.2\null }).
\begin{enumerate}[label=\textup{(\roman*)}]
  \item\ilb{item:ggray-lower-variation-open} For every $v\in\R^n$, $\operatorname{var}(v')\geq\operatorname{var}(v)$ for all $v'\in\R^n$ sufficiently close to $v$; hence $\{v\in\R^n:\operatorname{var}(v)\geq q\}$ is open in $\R^n$.
  \item\ilb{item:ggray-upper-variation-closed} The set $\{v\in\R^n:\overline{\operatorname{var}}(v)\geq q\}$ is closed in $\R^n$.
\end{enumerate}
\end{lemma}
\begin{proof}[prf:ggray-lower-variation-open]
\emph{Assertion~\lk{section*.2720}{\textup{{\textup  {(i)}}\null }}.}
Every $v'\in\R^n$ sufficiently close to $v$ agrees in sign with $v$ on every nonzero entry of $v$.
Every sign completion of $v'$ is therefore a sign completion of $v$, which gives $\operatorname{var}(v')\geq\operatorname{var}(v)$ and hence openness of $\{\operatorname{var}\geq q\}$.

\emph{Assertion~\lk{section*.2721}{\textup{{\textup  {(ii)}}\null }}.}
A vector $v\in\R^n$ satisfies $\overline{\operatorname{var}}(v)\geq q$ if and only if there exists $s\in\{\pm1\}^n$ with $\#\{1\leq r<n:s_r\neq s_{r+1}\}\geq q$ such that $s_r v_r\geq0$ for every $1\leq r\leq n$ (\lk{definition.24.2.2}{Definition\nobreakspace 24.2.2\null }).
This expresses $\{v\in\R^n:\overline{\operatorname{var}}(v)\geq q\}$ as a finite union of closed subsets of $\R^n$.
\end{proof}

\begin{lemma}[Sign variation under products, moves, insertions, and merges]
\label{lem:ggray-variation-moves}
Let $n\geq0$ (\lk{definition.24.2.2}{Definition\nobreakspace 24.2.2\null }).
\begin{enumerate}[label=\textup{(\roman*)}]
  \item\ilb{item:ggray-variation-moves-concatenation-products}
  If $Q_1\subseteq\R^a$ is $k$-alternating and $Q_2\subseteq\R^b$ is $l$-alternating ($0\leq k\leq a$, $0\leq l\leq b$), then $Q_1\times Q_2\subseteq\R^{a+b}$ is $(k+l)$-alternating.
  Moreover, every nonzero $v\in\R^n$ with at least $k$ vanishing entries satisfies $\overline{\operatorname{var}}(v)\geq k$.
  \item\ilb{item:ggray-variation-moves-elementary}
  For $1\leq p<n$, $f\colon\R\to\R$ nondecreasing, and $S(z)=z-f(z_p)e_{p+1}$ or $S(z)=z-f(z_{p+1})e_p$, one has $\overline{\operatorname{var}}(S(z)-S(z'))\geq\overline{\operatorname{var}}(z-z')$ for all $z,z'\in\R^n$.
  If $f_1,\ldots,f_n\colon\R\to\R$ are strictly increasing and $S(z)=(f_1(z_1),\ldots,f_n(z_n))$, then $\overline{\operatorname{var}}(S(z)-S(z'))=\overline{\operatorname{var}}(z-z')$.
  \item\ilb{item:ggray-variation-moves-invariance}
  For every $v\in\R^n$, $\lambda\in\R\setminus\{0\}$, and $D\in D_n^{>0}$ (\lk{notation.24.2.8}{Notation\nobreakspace 24.2.8\null }), the vectors $\lambda v$ and $Dv$ have the same upper and lower sign variation as $v$.
  \item\ilb{item:ggray-variation-moves-insertion}
  Let $\iota\colon\{1,\ldots,n\}\to\{1,\ldots,n'\}$ be strictly increasing, let $\pi_\iota\colon\R^{n'}\to\R^n$ send $u\mapsto(u_{\iota(1)},\ldots,u_{\iota(n)})$, and let $u\in\R^{n'}\setminus\{0\}$.
  If $\pi_\iota u\neq0$, then $\overline{\operatorname{var}}(u)\geq\overline{\operatorname{var}}(\pi_\iota u)$; if $\pi_\iota u=0$, then $\overline{\operatorname{var}}(u)\geq n$.
  \item\ilb{item:ggray-variation-moves-merging}
  Let $n\geq1$, $1\leq j\leq n$, and $u\in\R^{n+1}\setminus\{0\}$ with $(u_j,u_{j+1})=(a_1,a_2)$.
  Let $\bar u\in\R^n$ be obtained from $u$ by replacing $(u_j,u_{j+1})$ with $\mu=\alpha a_1+\gamma a_2$, where $\alpha,\gamma\geq0$ and $a_1a_2\leq0$ whenever $\mu=0$.
  If $\bar u\neq0$, then $\overline{\operatorname{var}}(u)\geq\overline{\operatorname{var}}(\bar u)$; if $\bar u=0$, then $\overline{\operatorname{var}}(u)\geq n$.
\end{enumerate}
\end{lemma}
\begin{proof}[prf:ggray-variation-moves]
\emph{Assertion~\lk{section*.2723}{\textup{{\textup  {(i)}}\null }}.}
For a nonzero $v\in\R^n$ with at least $k$ vanishing entries, completing each maximal run of zeros with alternating signs starting opposite to an adjacent nonzero entry yields at least $k$ sign changes.
Now let $u_1\in\R^a$ and $u_2\in\R^b$ be not both zero, with $\overline{\operatorname{var}}(u_1)\geq k$ whenever $u_1\neq0$ and $\overline{\operatorname{var}}(u_2)\geq l$ whenever $u_2\neq0$.
If $a=0$ or $b=0$, then $k=0$ or $l=0$, respectively, and the hypothesis on the other vector gives $\overline{\operatorname{var}}(u_1,u_2)\geq k+l$.
Assume $a,b\geq1$.
If both $u_1\neq0$ and $u_2\neq0$, concatenating optimal sign completions yields $\overline{\operatorname{var}}(u_1,u_2)\geq k+l$.
If $u_1=0$, preceding an optimal sign completion $s$ of $u_2$ by $a$ alternating signs ending in $-s_1$ yields $a+\overline{\operatorname{var}}(u_2)\geq k+l$ sign changes.
If $u_2=0$, coordinate reversal preserves $\overline{\operatorname{var}}$ and takes $(u_1,0)$ to $(0,u_{1,a},\ldots,u_{1,1})$, so the preceding case gives $\overline{\operatorname{var}}(u_1,0)\geq b+k\geq k+l$.
Applying this to every nonzero chord $(u_1,u_2)$ of $Q_1\times Q_2$ proves that $Q_1\times Q_2$ is $(k+l)$-alternating.

\emph{Assertion~\lk{section*.2724}{\textup{{\textup  {(ii)}}\null }}.}
For $S(z)=z-f(z_p)e_{p+1}$, write $u=z-z'$; then $f(z_p)-f(z'_p)=\kappa u_p$ for some $\kappa\geq0$, so $u'=S(z)-S(z')=u-\kappa u_p e_{p+1}$.
Let $s$ be an optimal sign completion of $u$.
If $s_{p+1}u'_{p+1}\geq0$, then $s$ is a sign completion of $u'$; otherwise $s_{p+1}\kappa u_p=s_{p+1}(u_{p+1}-u'_{p+1})>0$, forcing $s_p=s_{p+1}$.
Reversing $s_{p+1}$ yields a sign completion $s'$ of $u'$ that gains a sign change at $(p,p+1)$ and loses at most one (at $(p+1,p+2)$), giving $\overline{\operatorname{var}}(u')\geq\overline{\operatorname{var}}(u)$.
For $S(z)=z-f(z_{p+1})e_p$, apply this argument to the reversed coordinates $(z_n,\ldots,z_1)$, which preserve $\overline{\operatorname{var}}$.
Coordinatewise strictly increasing maps preserve all coordinate signs of $z-z'$, hence preserve $\overline{\operatorname{var}}(z-z')$.

\emph{Assertion~\lk{section*.2725}{\textup{{\textup  {(iii)}}\null }}.}
The sign completions of $Dv$ are those of $v$, and $s\mapsto\operatorname{sgn}(\lambda)s$ is a bijection from the sign completions of $v$ to those of $\lambda v$ preserving $\#\{1\leq i<n:s_i\neq s_{i+1}\}$.

\emph{Assertion~\lk{section*.2726}{\textup{{\textup  {(iv)}}\null }}.}
If $\pi_\iota u=0$, then $u$ vanishes on the $n$ coordinates in $\iota(\{1,\ldots,n\})$, so $\overline{\operatorname{var}}(u)\geq n$ by~\lk{section*.2723}{\textup{{\textup  {(i)}}\null }}.
Suppose $\pi_\iota u\neq0$, and let $t\in\{\pm1\}^n$ be a sign completion of $\pi_\iota u$ attaining $\overline{\operatorname{var}}(\pi_\iota u)$.
Extend $t$ to a sign completion $s\in\{\pm1\}^{n'}$ of $u$ by setting $s_{\iota(r)}=t_r$ for $1\leq r\leq n$ and choosing $s_p\in\{\pm1\}$ with $s_p u_p\geq0$ for $p\notin\iota(\{1,\ldots,n\})$.
For every $1\leq r<n$ with $t_r\neq t_{r+1}$, we have $s_{\iota(r)}\neq s_{\iota(r+1)}$, so there exists $p$ with $\iota(r)\leq p<\iota(r+1)$ and $s_p\neq s_{p+1}$.
Because the intervals $[\iota(r),\iota(r+1)-1]$ ($1\leq r<n$) are pairwise disjoint, this gives $\overline{\operatorname{var}}(u)\geq\overline{\operatorname{var}}(\pi_\iota u)$.

\emph{Assertion~\lk{section*.2727}{\textup{{\textup  {(v)}}\null }}.}
Suppose first that $\bar u\neq0$, and choose an optimal sign completion of $\bar u$ assigning sign $\varepsilon\in\{\pm1\}$ to $\mu$.
We claim that either $\varepsilon a_1\geq0$ or $\varepsilon a_2\geq0$.
Indeed, if $\varepsilon a_1<0$ and $\varepsilon a_2<0$, then $a_1a_2>0$ and $\varepsilon\mu=\alpha(\varepsilon a_1)+\gamma(\varepsilon a_2)\leq0$; since $\varepsilon\mu\geq0$, this forces $\mu=0$ with $a_1a_2>0$, contradicting the hypothesis.
Assigning $\varepsilon$ to an entry among $a_1,a_2$ compatible with $\varepsilon$ and an admissible sign to the other inserts one entry into the sign completion of $\bar u$, giving $\overline{\operatorname{var}}(u)\geq\overline{\operatorname{var}}(\bar u)$.
Suppose now that $\bar u=0$, so that $u=a_1e_j+a_2e_{j+1}$ with $a_1a_2\leq0$.
If one of $a_1,a_2$ vanishes, then $u$ has $n$ vanishing entries and~\lk{section*.2723}{\textup{{\textup  {(i)}}\null }} gives $\overline{\operatorname{var}}(u)\geq n$.
If both $a_1$ and $a_2$ are nonzero, then they have opposite signs, and alternatingly completing the remaining $n-1$ zeros outward gives $\overline{\operatorname{var}}(u)=n$.
\end{proof}

The proof of \lk{theorem.24.2.16}{Theorem\nobreakspace 24.2.16\null } uses two PL lemmas, \lk{lemma.24.2.12}{Lemma\nobreakspace 24.2.12\null } and \lk{lemma.24.2.14}{Lemma\nobreakspace 24.2.14\null }.

\begin{lemma}[Open PL injections]
\label{lem:ggray-open-pl-injection}
Let $X$ and $Y$ be polyhedra (\lk{definition.11.1.6}{Definition\nobreakspace 11.1.6\null }), and let $\Theta\colon X\to Y$ be an injective open PL map.
Then $W=\Theta(X)$ is open in $Y$, and $\Theta\colon X\to W$ is a PL homeomorphism for the open-subset PL structure on $W$ (\lk{definition.11.1.16}{Definition\nobreakspace 11.1.16\null }).
\end{lemma}
\begin{proof}[prf:ggray-open-pl-injection]
The set $W$ is open in $Y$ because $\Theta$ is open.
As a continuous open bijection onto $W$, the map $\Theta\colon X\to W$ is a homeomorphism.
Choose triangulations $(K,t)$ of $X$ and $(L,v)$ of $Y$ such that $v^{-1}\Theta t$ maps every simplex of $K$ affinely into a simplex of $L$ (\lk{definition.11.1.7}{Definition\nobreakspace 11.1.7\null }).
Applying \lk{lemma.11.1.15}{Lemma\nobreakspace 11.1.15\null } to the open subset $v^{-1}(W)\subseteq\abs{L}$ yields a compatible triangulation $(M,u)$ of $W$ such that, for every simplex $\tau\in M$, the restriction $v^{-1}u|_{\Delta^\tau}$ is an affine embedding into a simplex of $L$ (\lk{definition.11.1.16}{Definition\nobreakspace 11.1.16\null }).

Let $K_0\subseteq K$ be a finite subcomplex and put $X_0:=t(\abs{K_0})$.
Because $X_0$ is compact, its image $\Theta(X_0)\subseteq W$ is compact and meets only finitely many closed simplices of the locally finite complex $M$.
Hence there exists a finite subcomplex $M_0\subseteq M$ such that $W_0:=u(\abs{M_0})$ contains $\Theta(X_0)$.
Choose a finite subcomplex $L_0\subseteq L$ containing the target simplices of every simplex of $K_0$ under $v^{-1}\Theta t$ and of every simplex of $M_0$ under $v^{-1}u$.
Because each simplex of $M_0$ embeds affinely via $v^{-1}u$ into a simplex of $L_0$, the space $W_0$ is a compact subpolyhedron of $v(\abs{L_0})\subseteq Y$ carrying the same PL structure.
Since $\Theta|_{X_0}\colon X_0\to v(\abs{L_0})$ is PL with image in $W_0$, the restriction $\Theta|_{X_0}\colon X_0\to W_0$ is a PL map between compact polyhedra, and therefore $\Theta|_{X_0}\colon X_0\to W$ is PL (\lk{proposition.A.11.2}{Proposition\nobreakspace A.11.2\null }).
Applying this to the closed simplex $t(\Delta^\alpha)$ for each $\alpha\in K$ and gluing along the locally finite cover of $X$ by its closed simplices shows that $\Theta\colon X\to W$ is PL (\lk{proposition.A.11.2}{Proposition\nobreakspace A.11.2\null }, \lk{proposition.A.11.13}{Proposition\nobreakspace A.11.13\null }).

To show that $\Theta^{-1}\colon W\to X$ is PL, fix a simplex $\tau_0\in M$ and set $N:=u(\Delta^{\tau_0})$.
Because $N$ is compact and $\Theta^{-1}$ is continuous, $\Theta^{-1}(N)$ is compact and meets only finitely many closed simplices of the locally finite complex $K$.
Choose a finite subcomplex $K_1\subseteq K$ such that $X_1:=t(\abs{K_1})$ contains $\Theta^{-1}(N)$, and choose a finite subcomplex $M_1\subseteq M$ such that $W_1:=u(\abs{M_1})$ contains $\Theta(X_1)$.
By the preceding paragraph, $\Theta|_{X_1}\colon X_1\to W_1$ is an injective PL map between compact polyhedra.
By \lk{section*.1248}{Lemma\nobreakspace 11.1.17\null \nobreakspace\textup{{\textup  {(ii)}}\null }}, its image $\Theta(X_1)$ is a closed subpolyhedron of $W_1$ and $\Theta|_{X_1}\colon X_1\xrightarrow{\cong}\Theta(X_1)$ is a PL homeomorphism with PL inverse.
Since $N\subseteq\Theta(X_1)$, the restriction $\Theta^{-1}|_N=(\Theta|_{X_1})^{-1}|_N\colon N\to X_1\hookrightarrow X$ is PL (\lk{proposition.A.11.2}{Proposition\nobreakspace A.11.2\null }).
The closed simplices $u(\Delta^\tau)$ ($\tau\in M$) form a locally finite cover of $W$ by compact closed subpolyhedra on each of which $\Theta^{-1}$ is PL.
Hence $\Theta^{-1}\colon W\to X$ is PL (\lk{proposition.A.11.2}{Proposition\nobreakspace A.11.2\null }, \lk{proposition.A.11.13}{Proposition\nobreakspace A.11.13\null }).
\end{proof}

\begin{lemma}[Fibrewise invariance of domain]
\label{lem:ggray-fibrewise-invariance-of-domain}
Let $i\geq0$, let $T$ be a locally compact Hausdorff space, let $U\subseteq\R^i\times T$ be open, and let $\Theta\colon U\to\R^i\times T$ be a continuous injection satisfying $\pr_T\circ\Theta=\pr_T$.
Then $\Theta$ is an open map.
\end{lemma}
\begin{proof}[prf:ggray-fibrewise-invariance-of-domain]
If $i=0$, then $\Theta$ is the open inclusion $U\hookrightarrow T$.
Assume $i\geq1$, let $U_0\subseteq U$ be open, and let $(w_1,t_1)\in U_0$.
Write $\Theta(w,t)=(\theta_t(w),t)$.
Since $T$ is locally compact Hausdorff, there exist a closed cube $D\subseteq\R^i$ of positive radius centred at $w_1$ and a compact neighbourhood $K_1\subseteq T$ of $t_1$ with $D\times K_1\subseteq U_0$.
For every $t\in K_1$, the map $\theta_t\colon D\to\R^i$ is a continuous injection, so $\theta_t(\operatorname{int}D)$ is open in $\R^i$ by invariance of domain.
Since $\theta_t$ is injective and $\partial D$ is compact, $\theta_t(w_1)\notin\theta_t(\partial D)$, so
\[
  \delta(t):=\operatorname{dist}_\infty\bigl(\theta_t(w_1),\,\theta_t(\partial D)\bigr)>0.
\]
Let $U_t\subseteq\R^i$ be the open cube of sup-norm radius $\delta(t)$ centred at $\theta_t(w_1)$.
Then $U_t$ is connected and disjoint from $\theta_t(\partial D)$, and $\theta_t(D)$ is closed in $\R^i$, so $U_t\cap\theta_t(D)=U_t\cap\theta_t(\operatorname{int}D)$ is nonempty, open, and closed in $U_t$, yielding $U_t\subseteq\theta_t(D)$.

Set $\delta_1:=\delta(t_1)>0$ and, for every $t\in K_1$,
\[
  \varepsilon(t):=\sup_{w\in D}\norm{\theta_t(w)-\theta_{t_1}(w)}_\infty.
\]
By the triangle inequality, $\abs{\delta(t)-\delta_1}\leq2\varepsilon(t)$.
By compactness of $D$ and continuity of $\Theta$ on $D\times K_1$, there exists an open neighbourhood $N\subseteq K_1$ of $t_1$ in $T$ on which $\varepsilon(t)<\delta_1/6$.
For every $t\in N$ and every $w'\in\R^i$ with $\norm{w'-\theta_{t_1}(w_1)}_\infty<\delta_1/3$, we have $\delta(t)>2\delta_1/3$ and
\[
  \norm{w'-\theta_t(w_1)}_\infty<\frac{\delta_1}{3}+\frac{\delta_1}{6}=\frac{\delta_1}{2}<\delta(t).
\]
Hence $w'\in U_t\subseteq\theta_t(D)$, so $(w',t)\in\Theta(D\times N)\subseteq\Theta(U_0)$.
Thus $\Theta(U_0)$ contains an open neighbourhood of $\Theta(w_1,t_1)$, so $\Theta$ is open.
\end{proof}

\begin{lemma}[Graph reparametrization of conical charts]
\label{lem:ggray-graph-reparametrization}
Let $n\geq0$ and $0\leq i\leq n$, let $S$ be a polyhedron (\lk{definition.11.1.6}{Definition\nobreakspace 11.1.6\null }), let $\Omega,\Omega'\subseteq\R^n\times S$ be open, and let $H\colon\Omega\xrightarrow{\cong}\Omega'$ be a PL homeomorphism satisfying $\pr_S\circ H=\pr_S$, with slices $H_\beta(x)=\pr_{\R^n}H(x,\beta)$ ($\beta\in S$).
Let $\mathcal E$ be a partition of $\Omega$ into connected sets, put $H_*\mathcal E=\{H(F'):F'\in\mathcal E\}$, and let $e\in F\in\mathcal E$.
Let $\varphi\colon V\times\Cone(L)\xrightarrow{\cong}W$ be a PL homeomorphism onto an open neighbourhood $W\subseteq\Omega$ of $e$, with $V\subseteq\R^i\times S$ connected and relatively open, $L\in\PLStrat$ compact, $\pr_S\circ\varphi=\pr_S\circ\pr_V$, $\varphi(V\times\{0\})=F\cap W$, and carrying the strata of $V\times\Cone(L)$ onto the members of $\mathcal E|_W$.
Assume that for every $c\in\Cone(L)$ and every $\beta\in S$, the restriction of $\last_i\circ H_\beta$ to $\ell^\varphi_{c,\beta}$ (\lk{definition.24.1.11}{Definition\nobreakspace 24.1.11\null }, \lk{notation.13.2.1}{Notation\nobreakspace 13.2.1\null }) is injective.
Then $H_*\mathcal E$ admits a row chart $\varphi'\colon V'\times\Cone(L)\xrightarrow{\cong}(H_*\mathcal E)|_{W'}$ at $H(e)$ of spatial dimension $i$ (\lk{definition.13.2.16}{Definition\nobreakspace 13.2.16\null }) such that every leaf $\ell^{\varphi'}_{c',\beta}$ lies in $H_\beta(\ell^\varphi_{c,\beta})$ for some $c\in\Cone(L)$.
In particular, for every $\Lambda\geq0$, if every image leaf $H_\beta(\ell^\varphi_{c,\beta})$ satisfies
\[
  \norm{(y-y')_{\leq n-i}}_\infty\leq\Lambda\norm{(y-y')_{>n-i}}_\infty
  \qquad\bigl(y,y'\in H_\beta(\ell^\varphi_{c,\beta})\bigr),
\]
then the same bound holds on every leaf $\ell^{\varphi'}_{c',\beta}$; over a row $S$ of $\DSt{k}\times P$, $\varphi'$ has slopes at most $\Lambda$ (\lk{definition.24.1.12}{Definition\nobreakspace 24.1.12\null }).
\end{lemma}
\begin{proof}[prf:ggray-graph-reparametrization]
Define the map
\[
  \Theta\colon V\times\Cone(L)\longrightarrow\R^i\times S\times\Cone(L),
  \qquad
  \Theta(v,c)=\bigl((\last_i,\pr_S)(H(\varphi(v,c))),\,c\bigr).
\]
Its components are PL (\lk{lemma.11.1.23}{Lemma\nobreakspace 11.1.23\null }), so $\Theta$ is PL for the product PL structure (\lk{lemma.11.1.24}{Lemma\nobreakspace 11.1.24\null }).
Since $\pr_S\circ H\circ\varphi=\pr_S\circ\pr_V$, the $S$-coordinate of $\Theta(v,c)$ is $\pr_S(v)$.

\emph{Step~1: $\Theta$ is injective.}
Let $(v,c),(v',c')\in V\times\Cone(L)$ satisfy $\Theta(v,c)=\Theta(v',c')$.
Then $c=c'$ and $\pr_S(v)=\pr_S(v')=:\beta$.
The points $x:=\pr_{\R^n}(\varphi(v,c))$ and $x':=\pr_{\R^n}(\varphi(v',c))$ lie in $\ell^\varphi_{c,\beta}$ and satisfy $\last_i(H_\beta(x))=\last_i(H_\beta(x'))$.
By hypothesis, $x=x'$.
Hence $\varphi(v,c)=\varphi(v',c)$, and injectivity of $\varphi$ gives $v=v'$.

\emph{Step~2: $\Theta$ is a PL homeomorphism onto an open subset.}
The polyhedron $T:=S\times\Cone(L)$ is locally compact Hausdorff (\lk{definition.11.1.6}{Definition\nobreakspace 11.1.6\null }, \lk{definition.11.1.22}{Definition\nobreakspace 11.1.22\null }), and $\Theta$ commutes with the projection to $T$.
By Step~1 and \lk{lemma.24.2.13}{Lemma\nobreakspace 24.2.13\null }, $\Theta$ is an open map.
Set $W_\Theta:=\Theta(V\times\Cone(L))\subseteq\R^i\times S\times\Cone(L)$.
By \lk{lemma.24.2.12}{Lemma\nobreakspace 24.2.12\null }, $W_\Theta$ is open in $\R^i\times S\times\Cone(L)$ and $\Theta\colon V\times\Cone(L)\xrightarrow{\cong}W_\Theta$ is a PL homeomorphism.

\emph{Step~3: the PL homeomorphism $\varphi'$ over $V'$.}
Write $e=\varphi(v_e,0)$ and put $u_e:=(\last_i,\pr_S)(H(e))$, so that $\Theta(v_e,0)=(u_e,0)\in W_\Theta$.
Because $L$ is compact, the open subcones $\Cone_{<\eta}(L)$ ($\eta>0$) form a neighbourhood basis of $0$ in $\Cone(L)$; because $S$ is a polyhedron (\lk{definition.11.1.6}{Definition\nobreakspace 11.1.6\null }), $\R^i\times S$ is locally connected.
Hence there exist a connected relatively open neighbourhood $V'\subseteq\R^i\times S$ of $u_e$ and $\eta>0$ such that $V'\times\Cone_{<\eta}(L)\subseteq W_\Theta$.
Let $\operatorname{sh}_\eta\colon\Cone(L)\xrightarrow{\cong}\Cone_{<\eta}(L)$ be the stratified PL isomorphism of \lk{lemma.11.2.38}{Lemma\nobreakspace 11.2.38\null }, and define
\[
  \varphi':=H\circ\varphi\circ\Theta^{-1}\circ(\id_{V'}\times\operatorname{sh}_\eta)\colon V'\times\Cone(L)\longrightarrow\Omega',
  \qquad
  W':=\varphi'\bigl(V'\times\Cone(L)\bigr).
\]
Put $W_0:=\varphi(\Theta^{-1}(V'\times\Cone_{<\eta}(L)))$.
Then $W_0$ is open in $W$, $W'=H(W_0)$ is open in $\Omega'$, and $\varphi'\colon V'\times\Cone(L)\xrightarrow{\cong}W'$ is a PL homeomorphism satisfying $(\last_i,\pr_S)\circ\varphi'=\pr_{V'}$.

\emph{Step~4: $\varphi'$ carries strata onto members of $(H_*\mathcal E)|_{W'}$ and its leaves lie in image leaves.}
By \lk{definition.11.2.26}{Definition\nobreakspace 11.2.26\null }, $L$ admits a compatible locally finite triangulation, which is finite because $L$ is compact, so $L$ has finitely many strata.
Hence $\Cone(L)$ has finitely many strata (\lk{definition.11.2.15}{Definition\nobreakspace 11.2.15\null }), and every stratum $\sigma$ of $\Cone(L)$ satisfies $\operatorname{sh}_\eta(\sigma)=\sigma\cap\Cone_{<\eta}(L)$ (\lk{section*.1283}{Lemma\nobreakspace 11.2.24\null \nobreakspace\textup{{\textup  {(i)}}\null }}, \lk{section*.1284}{Lemma\nobreakspace 11.2.24\null \nobreakspace\textup{{\textup  {(ii)}}\null }}).
Since $V$ and $V'$ are connected, the strata of $V\times\Cone(L)$ and $V'\times\Cone(L)$ are the products $V\times\sigma$ and $V'\times\sigma$.
Because $\Theta$ preserves the $\Cone(L)$-coordinate, every stratum $\sigma$ of $\Cone(L)$ satisfies
\[
  \varphi(V\times\sigma)\cap W_0=\varphi\bigl(\Theta^{-1}(V'\times\operatorname{sh}_\eta(\sigma))\bigr),
  \qquad
  \varphi'(V'\times\sigma)=H\bigl(\varphi(V\times\sigma)\cap W_0\bigr).
\]
Each set $\varphi(V\times\sigma)\cap W_0$ is nonempty and connected, as the homeomorphic image of $V'\times\operatorname{sh}_\eta(\sigma)$ under $\varphi\circ\Theta^{-1}$.

Fix $F'\in\mathcal E$ with $F'\cap W_0\neq\varnothing$ (if $F'\cap W_0=\varnothing$, then $H(F')\cap W'=\varnothing$).
The members of $\mathcal E|_W$ contained in $F'$ are the connected components of $F'\cap W$, and they are the sets $\varphi(V\times\sigma)$ contained in $F'$.
Since there are finitely many of them, each is both closed and open in $F'\cap W$.
Consequently, the sets $\varphi(V\times\sigma)\cap W_0$ contained in $F'$ form a finite partition of $F'\cap W_0$ into nonempty connected clopen subsets, so they are the connected components of $F'\cap W_0$.
Because $H$ is a homeomorphism, the sets $\varphi'(V'\times\sigma)$ contained in $H(F')$ are the connected components of $H(F')\cap W'$.
Hence $\varphi'$ carries the strata of $V'\times\Cone(L)$ onto the members of $(H_*\mathcal E)|_{W'}$, with $\varphi'(V'\times\{0\})=H(F)\cap W'$ and $\varphi'(u_e,0)=H(e)$.
Thus $\varphi'$ is a row chart of $H_*\mathcal E$ at $H(e)$ of spatial dimension $i$ (\lk{definition.13.2.16}{Definition\nobreakspace 13.2.16\null }).

Finally, fix $c'\in\Cone(L)$ and $\beta\in S$, and put $c:=\operatorname{sh}_\eta(c')\in\Cone_{<\eta}(L)$.
For every $z\in\ell^{\varphi'}_{c',\beta}$, there exists $w'\in\R^i$ with $(w',\beta)\in V'$ and $\varphi'((w',\beta),c')=(z,\beta)$.
Writing $\Theta^{-1}((w',\beta),c)=((w,\beta),c)$ with $(w,\beta)\in V$ gives $(z,\beta)=H(\varphi((w,\beta),c))$, so $z\in H_\beta(\ell^\varphi_{c,\beta})$.
Hence $\ell^{\varphi'}_{c',\beta}\subseteq H_\beta(\ell^\varphi_{c,\beta})$, so a bound on all pairs of points of the image leaves holds on every leaf of $\varphi'$.
\end{proof}

\begin{lemma}[Slope bound of a flag-positive matrix]
\label{lem:ggray-tp-slope-bound}
Let $n\geq0$ and let $A\in\mathrm{GL}^{>0}(\FlagR{n},\R^n)$ (\lk{definition.24.2.3}{Definition\nobreakspace 24.2.3\null }).
There exists a constant $C_A\in[1,\infty)$, depending only on $A$, such that for every $0\leq q<n$ and every $u\in\R^n$ (\lk{convention.24.1.1}{Convention\nobreakspace 24.1.1\null }, \lk{definition.24.2.2}{Definition\nobreakspace 24.2.2\null }),
\[
  \overline{\operatorname{var}}(Au)\geq q
  \quad\Longrightarrow\quad
  \norm{u_{\leq q}}_\infty\leq C_A\norm{u_{>q}}_\infty.
\]
\end{lemma}
\begin{proof}[prf:ggray-tp-slope-bound]
If $n=0$, take $C_A=1$; the condition $0\leq q<n$ is vacuous.
Assume $n\geq1$.
For every $0\leq q<n$, define
\[
  \mathcal S_q(A):=\bigl\{u\in\R^n:\norm{u}_\infty=1,\ \overline{\operatorname{var}}(Au)\geq q\bigr\}.
\]
By \lk{section*.2721}{Lemma\nobreakspace 24.2.10\null \nobreakspace\textup{{\textup  {(ii)}}\null }} and continuity of $u\mapsto Au$, each $\mathcal S_q(A)$ is closed in the compact sphere $\{\norm{u}_\infty=1\}$, hence compact.
Suppose for contradiction that some $u\in\mathcal S_q(A)$ satisfies $u_{>q}=0$.
The set $\{0,Au\}$ has two distinct points and is $q$-alternating (\lk{definition.24.2.2}{Definition\nobreakspace 24.2.2\null }).
Their images under $\last_{n-q}\circ A^{-1}$ are both zero, contradicting \lk{definition.24.2.3}{Definition\nobreakspace 24.2.3\null }.
Hence $\norm{u_{>q}}_\infty>0$ on every compact set $\mathcal S_q(A)$, so we may set
\[
  C_A:=\max\Bigl(\{1\}\cup\bigl\{\norm{u_{>q}}_\infty^{-1}:0\leq q<n,\ u\in\mathcal S_q(A)\bigr\}\Bigr)\in[1,\infty).
\]
Let $0\leq q<n$ and $u\in\R^n$ satisfy $\overline{\operatorname{var}}(Au)\geq q$.
If $u=0$, then $\norm{u_{\leq q}}_\infty=0=C_A\norm{u_{>q}}_\infty$.
If $u\neq0$, then positive-scalar invariance of $\overline{\operatorname{var}}$ (\lk{section*.2725}{Lemma\nobreakspace 24.2.11\null \nobreakspace\textup{{\textup  {(iii)}}\null }}) places $u/\norm{u}_\infty\in\mathcal S_q(A)$, so $\norm{u_{\leq q}}_\infty\leq\norm{u}_\infty\leq C_A\norm{u_{>q}}_\infty$.
\end{proof}

\begin{theorem}[Flag-positive matrices tame alternating families]
\label{thm:ggray-sign-variation}
Let $n,k\geq0$, let $P$ be a parameter polytope (\lk{convention.24.1.1}{Convention\nobreakspace 24.1.1\null }), put $B=\DSt{k}\times P$, let $A\in\mathrm{GL}^{>0}(\FlagR{n},\R^n)$ (\lk{definition.24.2.3}{Definition\nobreakspace 24.2.3\null }), and let $C_A\in[1,\infty)$ be the constant of \lk{lemma.24.2.15}{Lemma\nobreakspace 24.2.15\null }.
Let $Z$ be an alternating family of dimension $n$ over $B$ (\lk{definition.24.2.4}{Definition\nobreakspace 24.2.4\null }).
\begin{enumerate}[label=\textup{(\roman*)}]
  \item\ilb{item:ggray-sign-variation-tame} The partition $A^{-1}Z$ (\lk{notation.24.2.8}{Notation\nobreakspace 24.2.8\null }) is a $C_A$-tame flagged-stratified family over $B$ (\lk{definition.13.2.25}{Definition\nobreakspace 13.2.25\null }, \lk{definition.24.1.12}{Definition\nobreakspace 24.1.12\null }).
  \item\ilb{item:ggray-sign-variation-uniform-bounds-positive-linear-positioning} If $Z$ has finite polyhedral fibres (\lk{definition.24.1.2}{Definition\nobreakspace 24.1.2\null }), then $Z\in\Past_{\mathrm{alt}}^+(\R^n\times B)$ if and only if $A^{-1}Z\in\Past_{\mathrm{tame}}^+(\FlagR{n}\times B)$ (\lk{notation.24.1.13}{Notation\nobreakspace 24.1.13\null }); in particular,
  \[
    A^{-1}\Past_{\mathrm{alt}}^+(\R^n\times B)
    \subseteq\Past_{\mathrm{tame},C_A}^+(\FlagR{n}\times B)
    \subseteq\Past_{\mathrm{tame}}^+(\FlagR{n}\times B).
  \]
\end{enumerate}
\end{theorem}
\begin{proof}[prf:ggray-sign-variation]
By \lk{convention.24.2.7}{Convention\nobreakspace 24.2.7\null }, we may assume $n\geq1$.
Set $E:=A^{-1}Z=(A\times\id_B)^*Z$, a substratification of $\R^n\times B$ (\lk{section*.1383}{Lemma\nobreakspace 13.3.3\null \nobreakspace\textup{{\textup  {(iii)}}\null }}).

\emph{Assertion~\lk{section*.2733}{\textup{{\textup  {(i)}}\null }}.}
Fix a row $S$ of $B$, a stratum $F$ of $Z_S$, a point $e\in F$, and an alternating chart $\varphi\colon V\times\Cone(L)\xrightarrow{\cong}Z_S|_O$ at $e$ with $V\subseteq\R^i\times S$ connected and relatively open, $0\leq i\leq n$ (\lk{definition.24.2.4}{Definition\nobreakspace 24.2.4\null }).
Put $q:=n-i$.
The row $S$ is a locally polyhedral subset of $B$, hence a polyhedron (\lk{definition.11.1.20}{Definition\nobreakspace 11.1.20\null }), and the pieces of $Z_S$ are connected (\lk{definition.11.2.26}{Definition\nobreakspace 11.2.26\null }, \lk{definition.13.2.11}{Definition\nobreakspace 13.2.11\null }).
Set $H:=A^{-1}\times\id_S$ on $\Omega=\Omega':=\R^n\times S$, so that $H_\beta=A^{-1}$ for every $\beta\in S$ and $H_*(Z_S)=E_S$.
For every $c\in\Cone(L)$ and every $\beta\in S$, the leaf $\ell^\varphi_{c,\beta}$ is $q$-alternating, so $\last_i\circ A^{-1}=\last_{n-q}\circ A^{-1}$ is injective on $\ell^\varphi_{c,\beta}$ by \lk{definition.24.2.3}{Definition\nobreakspace 24.2.3\null }.
For all $y,y'\in A^{-1}(\ell^\varphi_{c,\beta})$, if $y\neq y'$ then $Ay$ and $Ay'$ are distinct points of the $q$-alternating set $\ell^\varphi_{c,\beta}$, forcing $0\leq q<n$ and $\overline{\operatorname{var}}(A(y-y'))\geq q$, whence $\norm{(y-y')_{\leq q}}_\infty\leq C_A\norm{(y-y')_{>q}}_\infty$ by \lk{lemma.24.2.15}{Lemma\nobreakspace 24.2.15\null } (trivial when $y=y'$).
By \lk{lemma.24.2.14}{Lemma\nobreakspace 24.2.14\null }, $E_S$ admits a row chart $\varphi'$ at $H(e)$ of spatial dimension $i$ with slopes at most $C_A$.
Since every point of $E_S$ has the form $H(e)$ for some $e\in Z_S$, $E$ is a $C_A$-tame flagged-stratified family over $B$ (\lk{corollary.13.4.44}{Corollary\nobreakspace 13.4.44\null }, \lk{definition.24.1.12}{Definition\nobreakspace 24.1.12\null }).

\emph{Assertion~\lk{section*.2734}{\textup{{\textup  {(ii)}}\null }}.}
Assume that $Z$ has finite polyhedral fibres.
Then every component-refined fibre $E_\beta=A^{-1}(Z_\beta)$ ($\beta\in B$) is finite polyhedral (\lk{section*.1384}{Lemma\nobreakspace 13.3.3\null \nobreakspace\textup{{\textup  {(iv)}}\null }}, \lk{definition.24.1.2}{Definition\nobreakspace 24.1.2\null }).
Since $E$ is $C_A$-tame by~\lk{section*.2733}{\textup{{\textup  {(i)}}\null }}, \lk{notation.24.1.13}{Notation\nobreakspace 24.1.13\null } and \lk{lemma.24.1.22}{Lemma\nobreakspace 24.1.22\null } show that $E\in\Past_{\mathrm{tame}}^+(\FlagR{n}\times B)$ if and only if $E\to B$ has normalized rowwise products.
Applying \lk{section*.2703}{Lemma\nobreakspace 24.1.21\null \nobreakspace\textup{{\textup  {(ii)}}\null }} to the stratified PL isomorphism $A\times\id_B\colon E\xrightarrow{\cong}Z$ and its inverse identifies this condition with normalized rowwise products of $Z\to B$, hence with $Z\in\Past_{\mathrm{alt}}^+(\R^n\times B)$ (\lk{section*.2713}{Definition\nobreakspace 24.2.4\null \nobreakspace\textup{{\textup  {(ii)}}\null }}).
Since $E$ is $C_A$-tame, the final inclusions follow.
\end{proof}

\begin{proposition}[Flag-positivity and initial-column minors]
\label{prop:ggray-tp-characterization}
Let $n\geq0$ and let $A\in\mathrm{GL}_n(\R)$.
Then the following two conditions are equivalent:
\begin{enumerate}[label=\textup{(\roman*)}]
  \item\ilb{item:ggray-tp-characterization-injective} for every $0\leq q\leq n$, the map $\last_{n-q}\circ A^{-1}$ (\lk{notation.13.2.1}{Notation\nobreakspace 13.2.1\null }) is injective on every $q$-alternating subset of $\R^n$ (\lk{definition.24.2.2}{Definition\nobreakspace 24.2.2\null });
  \item\ilb{item:ggray-tp-characterization-column-signs} there exists $\varepsilon\in\{\pm1\}^n$ such that $A\diag(\varepsilon)\in\mathrm{GL}^{>0}(\FlagR{n},\R^n)$ (\lk{definition.24.2.3}{Definition\nobreakspace 24.2.3\null }).
\end{enumerate}
Moreover, when these conditions hold, the sign vector $\varepsilon\in\{\pm1\}^n$ is unique.
In particular, $A$ is flag-positive if and only if every initial-column minor $\det A[I;\,1,\ldots,q]$ is positive, for $1\leq q\leq n$ and $q$-subsets $I\subseteq\{1,\ldots,n\}$ in increasing order.
Thus $\mathrm{GL}^{>0}(\FlagR{n},\R^n)$ is open in $\mathrm{GL}_n(\R)$.
\end{proposition}
\begin{proof}[prf:ggray-tp-characterization]
For each $0\leq q\leq n$, let $W_q\subseteq\R^n$ be the span of the first $q$ columns of $A$, so that $W_q=\ker(\last_{n-q}\circ A^{-1})$ (\lk{notation.13.2.1}{Notation\nobreakspace 13.2.1\null }).
For each $0\leq q\leq n$, the map $\last_{n-q}\circ A^{-1}$ is injective on every $q$-alternating subset of $\R^n$ if and only if every nonzero $v\in W_q$ satisfies $\overline{\operatorname{var}}(v)\leq q-1$.
Indeed, the difference of two distinct points with the same image under $\last_{n-q}\circ A^{-1}$ lies in $W_q\setminus\{0\}$; conversely, for every $v\in W_q\setminus\{0\}$ with $\overline{\operatorname{var}}(v)\geq q$, the pair $\{0,v\}$ is $q$-alternating by \lk{section*.2725}{Lemma\nobreakspace 24.2.11\null \nobreakspace\textup{{\textup  {(iii)}}\null }}.
For $q=0$, both conditions hold because $W_0=\{0\}$ and $A^{-1}$ is injective.
Applying \lk{proposition.A.13.1}{Proposition\nobreakspace A.13.1\null } to $A[\,\cdot\,;\,1,\ldots,q]$ for each $1\leq q\leq n$ shows that~\lk{section*.2736}{\textup{{\textup  {(i)}}\null }} holds if and only if, for every $1\leq q\leq n$, there exists $\sigma_q\in\{\pm1\}$ such that every $q$-subset $I\subseteq\{1,\ldots,n\}$ satisfies
\[
  \operatorname{sgn}\bigl(\det A[I;\,1,\ldots,q]\bigr)=\sigma_q.
\]
Right multiplication by $\diag(\varepsilon)$ preserves every $W_q$, and hence preserves the injectivity condition.
When that condition holds, the leading principal minor of order $q$ has sign $\sigma_q$.
The leading principal minors of $A\diag(\varepsilon)$ are therefore positive precisely when $\varepsilon_1\cdots\varepsilon_q=\sigma_q$ for every $q$.
Taking $\sigma_0=1$, the unique solution is $\varepsilon_q=\sigma_{q-1}\sigma_q$.
Conversely, if $A\diag(\varepsilon)$ is flag-positive, invariance of the injectivity condition under column sign changes gives~\lk{section*.2736}{\textup{{\textup  {(i)}}\null }}.
Taking $\varepsilon=(1,\ldots,1)$ shows that under injectivity the orientation condition is equivalent to positivity of all the initial-column minors.
The minor inequalities are open.
\end{proof}

The first $q$ columns of a flag-positive matrix orient their span $W_q$ by the positive Pl\"ucker coordinates of \lk{proposition.24.2.17}{Proposition\nobreakspace 24.2.17\null }.
Right multiplication by an upper triangular matrix with positive diagonal preserves each $W_q$ and its orientation.
Conversely, two frames defining the same oriented flag differ by a unique such right factor.
The positive leading Pl\"ucker coordinate of each $W_q$ determines its orientation, so forgetting orientations identifies these oriented flags with the Pl\"ucker-positive complete flags.
For $n\leq1$ there is one such flag.
For $n\geq2$ the Pl\"ucker-positive locus is Lusztig's totally positive part \cite[{Theorem~1.1}]{BK23}, which is an open cell \cite[{Proposition~8, with $w=e$ and $w'=w_0$}]{Rie99}.

\begin{notation}[Fixed-frame models]
\label{not:ggray-fixed-frame-models}
For $n,k\geq0$, a parameter polytope $P$, $B=\DSt{k}\times P$, and $A\in\mathrm{GL}_n(\R)$ (\lk{notation.24.2.8}{Notation\nobreakspace 24.2.8\null }), write
\[
  A^{-1}\Past_{\mathrm{alt}}^+(\R^n\times B)
  =\bigl\{A^{-1}Z:Z\in\Past_{\mathrm{alt}}^+(\R^n\times B)\bigr\}
\]
(\lk{definition.24.2.4}{Definition\nobreakspace 24.2.4\null }, \lk{convention.24.2.7}{Convention\nobreakspace 24.2.7\null }).
\end{notation}

\begin{definition}[Pascal coordinates]
\label{def:ggray-pascal-coordinates}
For $n\geq1$, the \emph{Pascal matrix} $\Pasc_n$ is the $n\times n$ real matrix with entries
\[
  (\Pasc_n)_{ij}=\binom{i-1}{j-1}
  \qquad(1\leq i,j\leq n),
\]
where $\binom{a}{b}=0$ for $b>a$; put $\Pasc_0=\id_{\R^0}$.
For $n,k\geq0$, a parameter polytope $P$, and $B=\DSt{k}\times P$, the \emph{Pascal model} in dimension $n$ is $\Pasc_n^{-1}\Past_{\mathrm{alt}}^+(\R^n\times B)$ (\lk{notation.24.2.18}{Notation\nobreakspace 24.2.18\null }).
\end{definition}

\begin{remark}[The moment curve in Pascal coordinates]
\label{rem:ggray-pascal-moment-curve}
The rows of $\Pasc_n$ evaluate the moment curve at $0,\ldots,n-1$ in the normalized Newton basis $p_j(t)=\binom{t}{j-1}$.
The first $q$ columns therefore span the same $q$-plane as the evaluations of $1,t,\ldots,t^{q-1}$.
\end{remark}

\begin{lemma}[The Pascal matrix]
\label{lem:ggray-pascal-minors}
Let $n\geq0$, and let $\Pasc_n$ be the Pascal matrix of \lk{definition.24.2.19}{Definition\nobreakspace 24.2.19\null }.
\begin{enumerate}[label=\textup{(\roman*)}]
  \item\ilb{item:ggray-pascal-minors-positivity}
    $\Pasc_n\in L_n^{>0}\subseteq\mathrm{GL}^{>0}(\FlagR{n},\R^n)$ (\lk{definition.24.2.3}{Definition\nobreakspace 24.2.3\null }).
  \item\ilb{item:ggray-pascal-minors-block-recursion}
    There exists a linear form $\ell_n\colon\R^n\to\R$ such that for every $(x,t)\in\R^n\times\R$,
    \[
      \Pasc_{n+1}(x,t)=\bigl(\Pasc_n x,\,t+\ell_n(x)\bigr).
    \]
\end{enumerate}
\end{lemma}
\begin{proof}[prf:ggray-pascal-minors]
\emph{Assertion~\lk{section*.2739}{\textup{{\textup  {(i)}}\null }}.}
For $n=0$, $\Pasc_0=\id_{\R^0}\in L_0^{>0}$ (\lk{convention.24.2.7}{Convention\nobreakspace 24.2.7\null }).
Assume $n\geq1$.
Because $\binom{i-1}{j-1}=0$ for $j>i$ and $\binom{i-1}{i-1}=1$, the matrix $\Pasc_n$ is lower unitriangular and therefore invertible.
Fix $1\leq q\leq n$ and $1\leq i_1<\cdots<i_q\leq n$.
For every $1\leq b\leq q$, column~$b$ of $\Pasc_n[i_1,\ldots,i_q;\,1,\ldots,q]$ evaluates the polynomial $\binom{t}{b-1}=\frac{1}{(b-1)!}t^{b-1}+\cdots$ at $t=i_1-1,\ldots,i_q-1$.
Adding linear combinations of earlier columns to each column reduces this submatrix to $\bigl[(i_a-1)^{b-1}/(b-1)!\bigr]_{a,b=1}^q$, whose determinant is the Vandermonde formula
\[
  \det\Pasc_n[i_1,\ldots,i_q;\,1,\ldots,q]
  =\frac{\prod_{1\leq a<b\leq q}(i_b-i_a)}{\prod_{b=1}^q(b-1)!}>0.
\]
Hence $\Pasc_n\in L_n^{>0}$ by \lk{proposition.24.2.17}{Proposition\nobreakspace 24.2.17\null }.

\emph{Assertion~\lk{section*.2740}{\textup{{\textup  {(ii)}}\null }}.}
For $n=0$, put $\ell_0=0$; then $\Pasc_1(0,t)=t=(\Pasc_0(0),t+\ell_0(0))$.
For $n\geq1$, the top-left $n\times n$ block of $\Pasc_{n+1}$ is $\Pasc_n$, the first $n$ entries of column~$n+1$ vanish, and $(\Pasc_{n+1})_{n+1,n+1}=1$.
Define $\ell_n\colon\R^n\to\R$ by $\ell_n(x)=\sum_{j=1}^n\binom{n}{j-1}x_j$; then every $(x,t)\in\R^n\times\R$ satisfies $\Pasc_{n+1}(x,t)=(\Pasc_n x,t+\ell_n(x))$.
\end{proof}

\begin{corollary}[Totally positive inverses are products of elementary factors]
\label{cor:ggray-inverse-shears}
Let $n\geq0$, $Q\in\mathrm{GL}_n^{>0}$, $a+b=n$, $Q_1\in\mathrm{GL}_a^{>0}$, and $Q_2\in\mathrm{GL}_b^{>0}$ (\lk{notation.24.2.8}{Notation\nobreakspace 24.2.8\null }).
When $n\geq1$, the matrices $Q^{-1}$ and $Q_2^{-1}\oplus Q_1^{-1}$ are finite products of elementary factors.
\end{corollary}
\begin{proof}[prf:ggray-inverse-shears]
By \lk{theorem.A.13.2}{Theorem\nobreakspace A.13.2\null }, $Q$ is a product of positive diagonal matrices and nonnegative adjacent shears $\id+c\mathbf E_{p,q}$, where $\lvert p-q\rvert=1$.
Inverse diagonal factors remain positive and inverse shear factors are $\id-c\mathbf E_{p,q}$.
Reverse the factors to obtain $Q^{-1}$. For $Q_2^{-1}\oplus Q_1^{-1}$, extend the factors of each block by the identity on the other block, which preserves adjacency.
\end{proof}

\begin{lemma}[Base change of conical and row charts]
\label{lem:ggray-chart-base-change}
Let $n\geq1$, let $B=\DSt{k}\times P$ and $B'=\DSt{\ell}\times P'$ (\lk{convention.24.1.1}{Convention\nobreakspace 24.1.1\null }), let $g\colon B'\to B$ be a stratified PL map sending rows into rows, and let $E$ be a substratification of $\R^n\times B$ refining the rows such that $g^*E$ is a substratification of $\R^n\times B'$ (\lk{definition.13.2.11}{Definition\nobreakspace 13.2.11\null }).
Let $S'$ be a row of $B'$ with $g(S')\subseteq S$ for a row $S$ of $B$, let $e'=(x_0,\beta'_0)\in\R^n\times S'$, and let $T'$ and $T$ be the strata of $(g^*E)_{S'}$ and $E_S$ containing $e'$ and $e=(x_0,g\beta'_0)$, respectively.
Let $0\leq i\leq n$, let $V\subseteq\R^i\times S$ be connected and relatively open, let $L\in\PLStrat$ be compact, let $O$ be an open neighbourhood of $e$ in $\R^n\times S$, and let
\[
  \varphi\colon V\times\Cone(L)\xrightarrow{\;\cong\;}E_S|_O,
  \qquad \pr_S\circ\varphi=\pr_S\circ\pr_V,
  \qquad \varphi(V\times\{0\})=T\cap O,
\]
be a stratified PL isomorphism.
Let $w_0\in\R^i$ be the point with $\varphi((w_0,g\beta'_0),0)=e$.

Then there exist a connected relatively open neighbourhood $V'\subseteq\{(w,\beta')\in\R^i\times S':(w,g\beta')\in V\}$ of $(w_0,\beta'_0)$, an open neighbourhood $O'$ of $e'$ in $\R^n\times S'$, and a stratified PL isomorphism
\[
  \varphi'\colon V'\times\Cone(L)\xrightarrow{\;\cong\;}(g^*E)_{S'}|_{O'},
  \qquad
  \varphi'\bigl((w,\beta'),c\bigr)=\bigl(\pr_{\R^n}\varphi((w,g\beta'),c),\,\beta'\bigr),
\]
carrying $V'\times\{0\}$ onto $T'\cap O'$.
Moreover, for every $c\in\Cone(L)$ and $\beta'\in S'$, $\ell^{\varphi'}_{c,\beta'}\subseteq\ell^\varphi_{c,g\beta'}$ (\lk{definition.24.1.11}{Definition\nobreakspace 24.1.11\null }), and if $\varphi$ is a row chart, then $\varphi'$ is a row chart.
\end{lemma}
\begin{proof}[prf:ggray-chart-base-change]
Since $\R^i\times S'$ is locally connected (\lk{definition.11.1.20}{Definition\nobreakspace 11.1.20\null }), choose a connected relatively open neighbourhood $V'\subseteq\{(w,\beta')\in\R^i\times S':(w,g\beta')\in V\}$ of $(w_0,\beta'_0)$.
Put $p=\id_{\R^n}\times g|_{S'}\colon\R^n\times S'\to\R^n\times S$ and
\[
  O':=\bigl\{(x,\beta')\in p^{-1}(O):(\pr_{\R^i}\pr_V\varphi^{-1}(x,g\beta'),\,\beta')\in V'\bigr\},
\]
an open neighbourhood of $e'$ in $\R^n\times S'$.
The map $\varphi'\colon V'\times\Cone(L)\to O'$ is PL (\lk{lemma.11.1.23}{Lemma\nobreakspace 11.1.23\null }, \lk{lemma.11.1.24}{Lemma\nobreakspace 11.1.24\null }, \lk{section*.1241}{Lemma\nobreakspace 11.1.13\null \nobreakspace\textup{{\textup  {(ii)}}\null }}), and its explicit two-sided PL inverse is
\[
  (\varphi')^{-1}(x,\beta')=\bigl((\pr_{\R^i}\pr_V\varphi^{-1}(x,g\beta'),\,\beta'),\,\pr_{\Cone(L)}\varphi^{-1}(x,g\beta')\bigr).
\]
Because $L$ is compact, $\Cone(L)$ has finitely many strata $\sigma$ (\lk{definition.11.2.26}{Definition\nobreakspace 11.2.26\null }, \lk{definition.11.2.15}{Definition\nobreakspace 11.2.15\null }).
For every stratum $T_1\in E_S$, the sets $\varphi(V\times\sigma)$ contained in $T_1$ form a finite partition of $T_1\cap O$ into clopen subsets, so their preimages $\varphi'(V'\times\sigma)$ form a finite partition of $p^{-1}(T_1)\cap O'$ into nonempty connected clopen subsets, which are therefore the connected components of $p^{-1}(T_1)\cap O'$.
Hence $\varphi'$ is a stratified PL isomorphism onto $(g^*E)_{S'}|_{O'}$.
For $\sigma=\{0\}$, the connected set $\varphi'(V'\times\{0\})=p^{-1}(T)\cap O'$ contains $e'$, so it lies in the connected component $T'$ of $p^{-1}(T)$ and equals $T'\cap O'$.
The inclusion $\ell^{\varphi'}_{c,\beta'}\subseteq\ell^\varphi_{c,g\beta'}$ follows from the formula for $\varphi'$, and if $(\last_i,\pr_S)\circ\varphi=\pr_V$, then $(\last_i,\pr_{S'})\circ\varphi'=\pr_{V'}$.
\end{proof}

\begin{lemma}[Base change of alternating and tame escape families]
\label{lem:ggray-alt-base-change}
Let $n,k\geq0$, let $P$ be a parameter polytope, put $B=\DSt{k}\times P$, and let $g\colon B'=\DSt{\ell}\times P'\to B$ be a stratified PL map sending rows into rows.
\begin{enumerate}[label=\textup{(\roman*)}]
  \item\ilb{item:ggray-alt-base-change-preservation} Row-refined base change $g^*$ (\lk{theorem.13.9.1}{Theorem\nobreakspace 13.9.1\null }) preserves $\Past_{\mathrm{alt}}^+(\R^n\times-)$, $\Past_{\mathrm{tame}}^+(\FlagR{n}\times-)$, and $\Past_{\mathrm{tame},\Lambda}^+(\FlagR{n}\times-)$, and satisfies $g^*(A^{-1}Z)=A^{-1}(g^*Z)$ for every $A\in\mathrm{GL}^{>0}(\FlagR{n},\R^n)$ and $Z\in\Past_{\mathrm{alt}}^+(\R^n\times B)$ (\lk{definition.24.2.3}{Definition\nobreakspace 24.2.3\null }, \lk{notation.24.2.8}{Notation\nobreakspace 24.2.8\null }).
  \item\ilb{item:ggray-alt-base-change-bisimplicial} Both $\Past_{\mathrm{alt}}^+(\R^n\times\DSt{\bullet}\times\Delta^\bullet)$ and $\Past_{\mathrm{tame}}^+(\FlagR{n}\times\DSt{\bullet}\times\Delta^\bullet)$ are bisimplicial sets, and every $A\in\mathrm{GL}^{>0}(\FlagR{n},\R^n)$ induces a map of bisimplicial sets $A^{-1}$ between them.
\end{enumerate}
\end{lemma}
\begin{proof}[prf:ggray-alt-base-change]
Every row of $B'$ is connected and maps into one row of $B$, so $g^*(\GlobeR{0}{0}\times B)=\GlobeR{0}{0}\times B'$ (\lk{definition.13.3.2}{Definition\nobreakspace 13.3.2\null }).
By \lk{convention.24.2.7}{Convention\nobreakspace 24.2.7\null }, we may therefore assume $n\geq1$.

\emph{Assertion~\lk{section*.2744}{\textup{{\textup  {(i)}}\null }}.}
Let $A\in\mathrm{GL}^{>0}(\FlagR{n},\R^n)$ and $Z\in\Past_{\mathrm{alt}}^+(\R^n\times B)$.
Then $A^{-1}Z=(A\times\id_B)^*Z$ (\lk{section*.1383}{Lemma\nobreakspace 13.3.3\null \nobreakspace\textup{{\textup  {(iii)}}\null }}), so \lk{section*.1384}{Lemma\nobreakspace 13.3.3\null \nobreakspace\textup{{\textup  {(iv)}}\null }} with $h=A$ gives
\[
  g^*(A^{-1}Z)=(A\times\id_{B'})^*(g^*Z)=A^{-1}(g^*Z).
\]
Put $A=\Pasc_n\in\mathrm{GL}^{>0}(\FlagR{n},\R^n)$ (\lk{section*.2739}{Lemma\nobreakspace 24.2.21\null \nobreakspace\textup{{\textup  {(i)}}\null }}) and $E=A^{-1}Z$.
By \lk{theorem.24.2.16}{Theorem\nobreakspace 24.2.16\null }, $E\in\Past_{\mathrm{tame}}^+(\FlagR{n}\times B)$, so $g^*E\in\Past^+(\FlagR{n}\times B')$ (\lk{section*.1552}{Theorem\nobreakspace 13.9.1\null \nobreakspace\textup{{\textup  {(iii)}}\null }}) and $g^*E$ has finite polyhedral fibres (as its fibres are fibres of $E$).
By \lk{lemma.24.1.22}{Lemma\nobreakspace 24.1.22\null }, $g^*E\to B'$ has normalized rowwise products.
Hence $g^*Z=A(g^*E)$ is a substratification (\lk{section*.1383}{Lemma\nobreakspace 13.3.3\null \nobreakspace\textup{{\textup  {(iii)}}\null }}) with normalized rowwise products (\lk{section*.2703}{Lemma\nobreakspace 24.1.21\null \nobreakspace\textup{{\textup  {(ii)}}\null }}) and finite polyhedral fibres.
By \lk{lemma.24.2.23}{Lemma\nobreakspace 24.2.23\null }, pulling back alternating charts of $Z$ yields alternating charts of $g^*Z$, so $g^*Z\in\Past_{\mathrm{alt}}^+(\R^n\times B')$.
Likewise, for $X\in\Past_{\mathrm{tame},\Lambda}^+(\FlagR{n}\times B)$, we have $g^*X\in\Past^+(\FlagR{n}\times B')$ (\lk{section*.1552}{Theorem\nobreakspace 13.9.1\null \nobreakspace\textup{{\textup  {(iii)}}\null }}) with finite polyhedral fibres, and \lk{lemma.24.2.23}{Lemma\nobreakspace 24.2.23\null } pulls back row charts with slopes at most $\Lambda$ to row charts of $g^*X$ with slopes at most $\Lambda$, giving $g^*X\in\Past_{\mathrm{tame},\Lambda}^+(\FlagR{n}\times B')$.
Taking the union over $\Lambda\geq0$ shows that $g^*$ preserves $\Past_{\mathrm{tame}}^+(\FlagR{n}\times-)$.

\emph{Assertion~\lk{section*.2745}{\textup{{\textup  {(ii)}}\null }}.}
Functoriality of $g^*$ is \lk{section*.1384}{Lemma\nobreakspace 13.3.3\null \nobreakspace\textup{{\textup  {(iv)}}\null }}, and commutation with $A^{-1}$ is~\lk{section*.2744}{\textup{{\textup  {(i)}}\null }}.
\end{proof}

\begin{notation}[Realized alternating and tame escape families]
\label{not:ggray-realized-families}
For $n,k\geq0$, write
\[
  \Past_{\mathrm{alt}}^+(\R^n)_k=\abs[\big]{\Past_{\mathrm{alt}}^+(\R^n\times\DSt{k}\times\Delta^\bullet)},
  \qquad
  \Past_{\mathrm{tame}}^+(\FlagR{n})_k=\abs[\big]{\Past_{\mathrm{tame}}^+(\FlagR{n}\times\DSt{k}\times\Delta^\bullet)}
\]
for the realizations of the bisimplicial sets of \lk{lemma.24.2.24}{Lemma\nobreakspace 24.2.24\null } in the index of $\Delta^\bullet$.
\end{notation}

\begin{notation}[Reversed fibre product]
\label{not:ggray-reversed-product}
For partitions $Z_1$ of $\R^a\times B$ and $Z_2$ of $\R^b\times B$ into locally polyhedral subsets, write
\[
  Z_1\otimes Z_2=Z_2\times_B Z_1
\]
for their component fibre product over $B$ (\lk{notation.24.1.16}{Notation\nobreakspace 24.1.16\null }), a partition of $\R^{a+b}\times B$.
Reversing the coordinate factors places $Z_2$ in the leading coordinates and $Z_1$ in the trailing coordinates, matching the lax Gray orientation of \lk{example.24.2.1}{Example\nobreakspace 24.2.1\null } and \lk{construction.24.5.7}{Construction\nobreakspace 24.5.7\null }.
\end{notation}

\Needspace{8\baselineskip}
\begin{proposition}[Alternating escape families form a strict graded monoid]
\label{prop:ggray-alt-monoid}
Let $a,b,k\geq0$, let $P$ be a parameter polytope, and put $B=\DSt{k}\times P$.
\begin{enumerate}[label=\textup{(\roman*)}]
  \item\ilb{item:ggray-alt-monoid-closure} For all $Z_1\in\Past_{\mathrm{alt}}^+(\R^a\times B)$ and $Z_2\in\Past_{\mathrm{alt}}^+(\R^b\times B)$, we have $Z_1\otimes Z_2\in\Past_{\mathrm{alt}}^+(\R^{a+b}\times B)$ (\lk{notation.24.2.26}{Notation\nobreakspace 24.2.26\null }).
  \item\ilb{item:ggray-alt-monoid-bisimplicial} The operation $\otimes$ is strictly associative, strictly unital with unit $\GlobeR{0}{0}\times B$ (\lk{convention.24.2.7}{Convention\nobreakspace 24.2.7\null }), satisfies $g^*(Z_1\otimes Z_2)=g^*Z_1\otimes g^*Z_2$ for every $g$ as in \lk{lemma.24.2.24}{Lemma\nobreakspace 24.2.24\null }, and makes $\coprod_{n\geq0}\Past_{\mathrm{alt}}^+(\R^n\times\DSt{\bullet}\times\Delta^\bullet)$ a strict graded monoid in bisimplicial sets.
  \item\ilb{item:ggray-alt-monoid-realized} Realization makes $\coprod_{n\geq0}\Past_{\mathrm{alt}}^+(\R^n)$ a strict graded monoid in simplicial spaces (\lk{notation.24.2.25}{Notation\nobreakspace 24.2.25\null }).
\end{enumerate}
\end{proposition}
\begin{proof}[prf:ggray-alt-monoid]
\emph{Assertion~\lk{section*.2747}{\textup{{\textup  {(i)}}\null }}.}
Put $A_1=\Pasc_a\in\mathrm{GL}^{>0}(\FlagR{a},\R^a)$ and $A_2=\Pasc_b\in\mathrm{GL}^{>0}(\FlagR{b},\R^b)$ (\lk{section*.2739}{Lemma\nobreakspace 24.2.21\null \nobreakspace\textup{{\textup  {(i)}}\null }}).
By \lk{theorem.24.2.16}{Theorem\nobreakspace 24.2.16\null } and \lk{lemma.24.1.22}{Lemma\nobreakspace 24.1.22\null }, $E_1=A_1^{-1}Z_1$ and $E_2=A_2^{-1}Z_2$ are flagged-stratified escape families over $B$ with normalized rowwise products.
By \lk{section*.2708}{Theorem\nobreakspace 24.1.23\null \nobreakspace\textup{{\textup  {(i)}}\null }}, $E_2\times_B E_1$ is a substratification of $\R^{b+a}\times B$; in particular $E_2\times_B E_1\in\PLStrat$, so it has normalized rowwise products by \lk{section*.2704}{Lemma\nobreakspace 24.1.21\null \nobreakspace\textup{{\textup  {(iii)}}\null }}.
Applying $A_2\oplus A_1$ yields
\[
  Z_1\otimes Z_2=Z_2\times_B Z_1=(A_2\oplus A_1)(E_2\times_B E_1)
\]
(\lk{section*.2695}{Lemma\nobreakspace 24.1.17\null \nobreakspace\textup{{\textup  {(ii)}}\null }}).
Hence $Z_1\otimes Z_2$ is a substratification (\lk{section*.1383}{Lemma\nobreakspace 13.3.3\null \nobreakspace\textup{{\textup  {(iii)}}\null }}) with normalized rowwise products (\lk{section*.2703}{Lemma\nobreakspace 24.1.21\null \nobreakspace\textup{{\textup  {(ii)}}\null }}).

Let $e=(x_2,x_1,\beta)\in\R^{b+a}\times S$ for a row $S$ of $B$, and for $r=1,2$ let $\varphi_r\colon V_r\times\Cone(L_r)\xrightarrow{\cong}(Z_r)_S|_{O_r}$ be an alternating chart at $(x_r,\beta)$ with $V_r\subseteq\R^{i_r}\times S$.
Choose a connected relatively open neighbourhood $U\subseteq S$ of $\beta$ and open boxes $D_r\subseteq\R^{i_r}$ such that $D_r\times U\subseteq V_r$ and $(x_r,\beta)\in\varphi_r(D_r\times U\times\{0\})$.
Restrict $\varphi_r$ to $(D_r\times U)\times\Cone(L_r)$.
The fibre product over $S$ of the restricted charts is a stratified PL isomorphism from $(D_2\times D_1\times U)\times\Cone(L_2)\times\Cone(L_1)$ onto a neighbourhood of $e$ in $(Z_1\otimes Z_2)_S$, since $D_2\times D_1\times U$ is connected (\lk{lemma.24.1.17}{Lemma\nobreakspace 24.1.17\null }).
Compose it with the stratified PL isomorphism $\Cone(L_2*L_1)\simeq_{\PL}\Cone(L_2)\times\Cone(L_1)$ (\lk{section*.1322}{Proposition\nobreakspace 11.4.3\null \nobreakspace\textup{{\textup  {(ii)}}\null }}).
If $T_r$ is the stratum of $(Z_r)_S$ containing $(x_r,\beta)$ and $O$ is the image of the resulting chart, then its zero section has image $(T_2\times_S T_1)\cap O$.
This set is connected and contains $e$, so it is the intersection of $O$ with the stratum of $(Z_1\otimes Z_2)_S$ containing $e$.
Each leaf of this chart lies in a product of leaves of $\varphi_2$ and $\varphi_1$, so it is $\bigl((b-i_2)+(a-i_1)\bigr)$-alternating by \lk{section*.2723}{Lemma\nobreakspace 24.2.11\null \nobreakspace\textup{{\textup  {(i)}}\null }}.
Hence this chart is an alternating chart of $Z_1\otimes Z_2$ at $e$.

For every $\beta\in B$, $(Z_1\otimes Z_2)_\beta=(Z_2)_\beta\times(Z_1)_\beta$ (\lk{section*.2694}{Lemma\nobreakspace 24.1.17\null \nobreakspace\textup{{\textup  {(i)}}\null }}).
Products of relatively open convex polyhedra are relatively open convex polyhedra, so this fibre is finite polyhedral (\lk{definition.24.1.2}{Definition\nobreakspace 24.1.2\null }).
Thus $Z_1\otimes Z_2\in\Past_{\mathrm{alt}}^+(\R^{a+b}\times B)$.

\emph{Assertion~\lk{section*.2748}{\textup{{\textup  {(ii)}}\null }}.}
For $Z_1,Z_2,Z_3$ of dimensions $a,b,c$ over $B$, under the flattened coordinate identification $\R^{c+b+a}\times B$, every locus $S_3\times_B S_2\times_B S_1$ ($S_r\in Z_r$) is locally polyhedral, hence locally connected, so its connected components are open in it.
Both $(Z_1\otimes Z_2)\otimes Z_3$ and $Z_1\otimes(Z_2\otimes Z_3)$ therefore have as pieces the connected components of the nonempty triple loci $S_3\times_B S_2\times_B S_1$, giving strict associativity.
Every stratum of an alternating escape family lies over a single row of $B$, so crossing over $B$ with the row stratification $\GlobeR{0}{0}\times B$ leaves every stratum unchanged, giving strict unitality.
For strict base-change compatibility, let $g\colon B'\to B$ be as in \lk{lemma.24.2.24}{Lemma\nobreakspace 24.2.24\null }, fix pieces $S_r\in Z_r$ ($r=1,2$) and a row $B'_m$ of $B'$, and put
\[
  M=\{(y,x,\beta'):\beta'\in B'_m,\ (x,g\beta')\in S_1,\ (y,g\beta')\in S_2\}.
\]
Because $M$ is locally polyhedral, its connected components are open in it.
Hence the pieces of $g^*(Z_1\otimes Z_2)$ contained in $M$ and the pieces of $g^*Z_1\otimes g^*Z_2$ contained in $M$ are both the connected components of $M$ (\lk{definition.11.2.43}{Definition\nobreakspace 11.2.43\null }).
Thus $g^*(Z_1\otimes Z_2)=g^*Z_1\otimes g^*Z_2$, and $g^*$ preserves alternating escape families by \lk{lemma.24.2.24}{Lemma\nobreakspace 24.2.24\null }.

\emph{Assertion~\lk{section*.2749}{\textup{{\textup  {(iii)}}\null }}.}
Realization in the external simplex direction is a left adjoint and preserves finite products (\lk{proposition.A.9.8}{Proposition\nobreakspace A.9.8\null }).
Hence it preserves the coproduct over $n$, the multiplication, and the unit, and $\coprod_{n\geq0}\Past_{\mathrm{alt}}^+(\R^n)$ is a strict graded monoid in simplicial spaces.
\end{proof}

\begin{lemma}[Alternating and tame families agree in dimension one]
\label{lem:ggray-alt-tame-dim-one}
Let $k\geq0$, let $P$ be a parameter polytope, and put $B=\DSt{k}\times P$.
Then $\Past_{\mathrm{alt}}^+(\R^1\times B)=\Past_{\mathrm{tame}}^+(\FlagR{1}\times B)$.
\end{lemma}
\begin{proof}[prf:ggray-alt-tame-dim-one]
Every subset of $\R^1$ is $0$-alternating, and the $1$-alternating subsets are those with at most one point (\lk{definition.24.2.2}{Definition\nobreakspace 24.2.2\null }).
Hence the identity $\id_{\R^1}$ lies in $\mathrm{GL}^{>0}(\FlagR{1},\R^1)$ (\lk{definition.24.2.3}{Definition\nobreakspace 24.2.3\null }).
If $Z\in\Past_{\mathrm{alt}}^+(\R^1\times B)$, then $Z=\id_{\R^1}^{-1}Z\in\Past_{\mathrm{tame}}^+(\FlagR{1}\times B)$ by \lk{section*.2734}{Theorem\nobreakspace 24.2.16\null \nobreakspace\textup{{\textup  {(ii)}}\null }}.
Conversely, let $X\in\Past_{\mathrm{tame}}^+(\FlagR{1}\times B)$.
Every point of every stratum of every row of $X$ has a row chart (\lk{corollary.13.4.44}{Corollary\nobreakspace 13.4.44\null }, \lk{definition.13.2.16}{Definition\nobreakspace 13.2.16\null }).
A row chart of spatial dimension $i$ is an alternating chart, because each of its leaves has at most one point when $i=0$ and is $0$-alternating when $i=1$.
Hence $X$ is an alternating family with finite polyhedral fibres, and $X=\id_{\R^1}^{-1}X$ gives $X\in\Past_{\mathrm{alt}}^+(\R^1\times B)$ by \lk{section*.2734}{Theorem\nobreakspace 24.2.16\null \nobreakspace\textup{{\textup  {(ii)}}\null }}.
\end{proof}

\begin{construction}[Clamping isotopies of elementary factors]
\label{con:ggray-clamping-isotopy}
Let $n\geq1$, and let $\varrho$ and the clamps $\clamp_{\varrho(\tau)}$ ($\tau\in[0,1]$) be those of \lk{convention.24.1.1}{Convention\nobreakspace 24.1.1\null }.
For an elementary factor $T$ (\lk{notation.24.2.8}{Notation\nobreakspace 24.2.8\null }), its \emph{clamping isotopy} is the map $\R^n\times[0,1]\to\R^n\times[0,1]$, $(z,\tau)\mapsto(F_\tau(z),\tau)$, where
\begin{equations*}[rL1rL]
  F_\tau(z)&=z-c\clamp_{\varrho(\tau)}(z_i)\,e_{i+1}
  &&\text{for }T=\id-c\mathbf E_{i+1,i},\\
  F_\tau(z)&=z-c\clamp_{\varrho(\tau)}(z_{i+1})\,e_i
  &&\text{for }T=\id-c\mathbf E_{i,i+1},\\
  F_\tau(z)&=\bigl(z_r+(\delta_r-1)\clamp_{\varrho(\tau)}(z_r)\bigr)_{r=1}^n
  &&\text{for }T=\diag(\delta_1,\ldots,\delta_n).
\end{equations*}
For a word $(T_1,\ldots,T_m)$ of elementary factors ($m\geq1$) with clamping isotopies $F^{(1)},\ldots,F^{(m)}$, the \emph{clamping isotopy} of $(T_1,\ldots,T_m)$ is
\[
  F_\tau=F^{(j)}_{m\tau-j+1}\circ T_{j-1}\cdots T_1
  \qquad\bigl(\tau\in[(j-1)/m,\,j/m],\ 1\leq j\leq m\bigr).
\]
For the empty word ($m=0$, with empty product $T=\id_{\R^n}$), the clamping isotopy is $F_\tau=\id_{\R^n}$ for all $\tau\in[0,1]$.
\end{construction}

\begin{lemma}[Clamping isotopies preserve alternating escape families]
\label{lem:ggray-clamping-isotopy}
Let $n\geq1$ and let $T=T_m\cdots T_1$ be a product of a word $(T_1,\ldots,T_m)$ of elementary factors ($m\geq0$, \lk{construction.24.2.29}{Construction\nobreakspace 24.2.29\null }).
For every $k\geq0$ and every parameter polytope $P$, the clamping isotopy of $(T_1,\ldots,T_m)$ maps $Z\times[0,1]$ into $\Past_{\mathrm{alt}}^+(\R^n\times\DSt{k}\times(P\times[0,1]))$ for every $Z\in\Past_{\mathrm{alt}}^+(\R^n\times\DSt{k}\times P)$, commutes strictly with base change, equals $\id$ at $\tau=0$, and equals $T$ at $\tau=1$.
\end{lemma}
\begin{proof}[prf:ggray-clamping-isotopy]
For $m=0$, $F_\tau=\id_{\R^n}$ and the assertions follow from \lk{section*.1382}{Lemma\nobreakspace 13.3.3\null \nobreakspace\textup{{\textup  {(ii)}}\null }} and \lk{section*.2705}{Lemma\nobreakspace 24.1.21\null \nobreakspace\textup{{\textup  {(iv)}}\null }}.
Assume first that $m=1$, and let $(z,\tau)\mapsto(F_\tau(z),\tau)$ be the clamping isotopy of an elementary factor $T$.
Define $(w,\tau)\mapsto(G_\tau(w),\tau)$ on $\R^n\times[0,1]$ by
\begin{equations*}[rL1rL]
  G_\tau(w)&=w+c\clamp_{\varrho(\tau)}(w_i)\,e_{i+1}
  &&\text{for }T=\id-c\mathbf E_{i+1,i},\\
  G_\tau(w)&=w+c\clamp_{\varrho(\tau)}(w_{i+1})\,e_i
  &&\text{for }T=\id-c\mathbf E_{i,i+1},\\
  G_\tau(w)&=\bigl(w_r+(\delta_r^{-1}-1)\clamp_{\delta_r\varrho(\tau)}(w_r)\bigr)_{r=1}^n
  &&\text{for }T=\diag(\delta_1,\ldots,\delta_n).
\end{equations*}
In the shear cases, $F_\tau$ and $G_\tau$ fix the driving coordinate and shift the adjacent coordinate by opposite amounts, so $G_\tau=F_\tau^{-1}$.
In the diagonal case, for $\delta>0$ and $r\in[0,\infty)$, the map $g_{\delta,r}(t)=t+(\delta-1)\clamp_r(t)$ maps $[-r,r]$ onto $[-\delta r,\delta r]$ by $t\mapsto\delta t$, $[r,\infty)$ onto $[\delta r,\infty)$ by $t\mapsto t+(\delta-1)r$, and $(-\infty,-r]$ onto $(-\infty,-\delta r]$ by $t\mapsto t-(\delta-1)r$; on each piece, $u\mapsto u+(\delta^{-1}-1)\clamp_{\delta r}(u)$ inverts $g_{\delta,r}$, and for $r=\infty$ both reduce to multiplication by $\delta$ and $\delta^{-1}$.
Hence $G_\tau=F_\tau^{-1}$ for every $\tau\in[0,1]$.

Because $\varrho\colon[0,1)\to[0,\infty)$ is PL (\lk{convention.24.1.1}{Convention\nobreakspace 24.1.1\null }) and $\clamp_r(t)=\max\{-r,\min\{r,t\}\}$ is PL in $(t,r)\in\R\times[0,\infty)$, both $(z,\tau)\mapsto(F_\tau(z),\tau)$ and $(w,\tau)\mapsto(G_\tau(w),\tau)$ are PL on $\R^n\times[0,1)$ (\lk{lemma.11.1.13}{Lemma\nobreakspace 11.1.13\null }, \lk{proposition.A.11.13}{Proposition\nobreakspace A.11.13\null }).
It remains to treat the points with $\tau=1$.
Put $d=1$ in the shear cases and $d=\min\{1,\delta_1,\ldots,\delta_n\}$ in the diagonal case.
For $D>0$ and $K=[-D,D]^n$, choose $\tau_0\in(0,1)$ with $d\varrho(\tau_0)\geq D$.
For $\tau\in[\tau_0,1]$, every clamp in $F_\tau$ and $G_\tau$ fixes the coordinates of the points of $K$, so $F_\tau|_K=T|_K$ and $G_\tau|_K=T^{-1}|_K$.
Hence both maps are PL on $K\times[\tau_0,1]$.
The sets $(-D,D)^n\times(\tau_0,1]$ obtained in this way for all $D>0$, together with $\R^n\times[0,1)$, form an open cover of $\R^n\times[0,1]$.
Therefore $(z,\tau)\mapsto(F_\tau(z),\tau)$ is a PL homeomorphism of $\R^n\times[0,1]$ over $[0,1]$ (\lk{section*.1265}{Lemma\nobreakspace 11.1.38\null \nobreakspace\textup{{\textup  {(i)}}\null }}), with $F_0=\id_{\R^n}$ and $F_1=T$.

Put $H(z,\beta,\tau)=(F_\tau(z),\beta,\tau)$ on $\R^n\times B\times[0,1]$.
For every $Z\in\Past_{\mathrm{alt}}^+(\R^n\times B)$, the pushforward $H(Z\times[0,1])=(H^{-1})^*(Z\times[0,1])$ is a substratification of $\R^n\times\DSt{k}\times(P\times[0,1])$ (\lk{proposition.11.4.3}{Proposition\nobreakspace 11.4.3\null }, \lk{section*.1383}{Lemma\nobreakspace 13.3.3\null \nobreakspace\textup{{\textup  {(iii)}}\null }}).
For every $\tau\in[0,1]$, the map $z_i\mapsto c\clamp_{\varrho(\tau)}(z_i)$ is nondecreasing (as $c\geq0$), and each $z_r\mapsto z_r+(\delta_r-1)\clamp_{\varrho(\tau)}(z_r)$ is strictly increasing (with positive slopes $\delta_r$ and $1$).
Hence \lk{section*.2724}{Lemma\nobreakspace 24.2.11\null \nobreakspace\textup{{\textup  {(ii)}}\null }} implies $\overline{\operatorname{var}}(F_\tau(z)-F_\tau(z'))\geq\overline{\operatorname{var}}(z-z')$ for all $z,z'\in\R^n$, so pushing forward alternating charts of $Z\times[0,1]$ along $H$ yields alternating charts of $H(Z\times[0,1])$.
For each fixed $\tau$, $F_\tau$ is affine on finitely many convex polyhedra (at most $3^n$), so every fibre $F_\tau(Z_\beta)$ is finite polyhedral (\lk{definition.24.1.2}{Definition\nobreakspace 24.1.2\null }).
Normalized rowwise products over $\DSt{k}\times(P\times[0,1])$ follow from \lk{lemma.24.1.21}{Lemma\nobreakspace 24.1.21\null }\lk{section*.2703}{\textup{{\textup  {(ii)}}\null }}, \lk{section*.2705}{\textup{{\textup  {(iv)}}\null }}.
Thus $H(Z\times[0,1])\in\Past_{\mathrm{alt}}^+(\R^n\times\DSt{k}\times(P\times[0,1]))$.
Since $F_\tau$ does not depend on $B$, the pushforward commutes strictly with base change and equals $\id$ at $\tau=0$ and $T$ at $\tau=1$.

Finally, for $m\geq2$, on each closed slab $\R^n\times[(j-1)/m,j/m]$ ($1\leq j\leq m$), the $m=1$ case shows that $(z,\tau)\mapsto(F^{(j)}_{m\tau-j+1}(T_{j-1}\cdots T_1 z),\tau)$ is a PL homeomorphism of $\R^n\times[(j-1)/m,j/m]$ over $[(j-1)/m,j/m]$, and adjacent slabs agree on $\R^n\times\{j/m\}$ (where both equal $T_j\cdots T_1$).
Gluing these $m$ PL homeomorphisms and their inverses across the closed slabs $\R^n\times[(j-1)/m,j/m]$ (\lk{section*.1266}{Lemma\nobreakspace 11.1.38\null \nobreakspace\textup{{\textup  {(ii)}}\null }}) yields a single global PL homeomorphism $(z,\tau)\mapsto(F_\tau(z),\tau)$ of $\R^n\times[0,1]$ over $[0,1]$, hence a global PL homeomorphism $H(z,\beta,\tau)=(F_\tau(z),\beta,\tau)$ of $\R^n\times B\times[0,1]$ over $B\times[0,1]$ with $F_0=\id_{\R^n}$ and $F_1=T_m\cdots T_1=T$.
For every $\tau\in[(j-1)/m,j/m]$, $F_\tau=F^{(j)}_{m\tau-j+1}\circ T_{j-1}\cdots T_1$ is a composite of single-factor maps, none of which decreases upper sign variation (\lk{section*.2724}{Lemma\nobreakspace 24.2.11\null \nobreakspace\textup{{\textup  {(ii)}}\null }}) and each of which is affine on finitely many convex polyhedra, so the same pushforward argument as for $m=1$ yields $H(Z\times[0,1])\in\Past_{\mathrm{alt}}^+(\R^n\times\DSt{k}\times(P\times[0,1]))$ commuting strictly with base change.
\end{proof}

\begin{corollary}[Elementary products are simplicially homotopic to the identity]
\label{cor:ggray-clamping-homotopy}
Let $n\geq1$, and let $T=T_m\cdots T_1$ be a finite product of a word $(T_1,\ldots,T_m)$ of elementary factors ($m\geq0$, \lk{construction.24.2.29}{Construction\nobreakspace 24.2.29\null }).
Then the clamping isotopy of $(T_1,\ldots,T_m)$ induces a simplicial homotopy $\id\simeq T$ on $\Past_{\mathrm{alt}}^+(\R^n\times\DSt{k}\times\Delta^\bullet)$, natural in $k\geq0$.
\end{corollary}
\begin{proof}[prf:ggray-clamping-homotopy]
For every $s\geq0$ and every $\alpha\colon[s]\to[1]$ in $\Delta$, write $\alpha_*\colon\Delta^s\to[0,1]$ for the induced affine map.
Pulling back the clamping isotopy of $(T_1,\ldots,T_m)$ on $\Delta^s$ (\lk{lemma.24.2.30}{Lemma\nobreakspace 24.2.30\null }) along $\id_{\DSt{k}}\times(\id_{\Delta^s},\alpha_*)$ defines a simplicial homotopy $\id\simeq T$ on $\Past_{\mathrm{alt}}^+(\R^n\times\DSt{k}\times\Delta^\bullet)$, natural in $k$ by strict base-change compatibility (\lk{lemma.24.2.24}{Lemma\nobreakspace 24.2.24\null }).
\end{proof}

\begin{lemma}[QR factors of flag-positive matrices]
\label{lem:ggray-flag-positive-qr}
Let $n\geq0$ and let $A\in\mathrm{GL}^{>0}(\FlagR{n},\R^n)$ (\lk{definition.24.2.3}{Definition\nobreakspace 24.2.3\null }).
There exists a unique factorization $A=QR$ with $Q$ an orthogonal $n\times n$ matrix and $R\in\mathrm{Up}_n^{>0}$ (\lk{notation.24.2.8}{Notation\nobreakspace 24.2.8\null }), and this factor satisfies $Q\in\mathrm{GL}^{>0}(\FlagR{n},\R^n)$.
\end{lemma}
\begin{proof}[prf:ggray-flag-positive-qr]
By \lk{convention.24.2.7}{Convention\nobreakspace 24.2.7\null }, we may assume $n\geq1$.
Because $A$ is invertible, Gram--Schmidt orthogonalization of its columns yields a factorization $A=QR$ with $Q$ orthogonal and $R\in\mathrm{Up}_n^{>0}$.
If $A=Q'R'$ is a second such factorization, then $Q^{\mathsf T}Q'=R(R')^{-1}$ is both orthogonal and in $\mathrm{Up}_n^{>0}$, hence diagonal with positive entries of square~$1$, hence $\id_n$; thus $Q=Q'$ and $R=R'$.
Since $R^{-1}\in\mathrm{Up}_n^{>0}$ is upper triangular with positive diagonal entries $R_{rr}^{-1}>0$, for every $1\leq q\leq n$ and every $q$-subset $I\subseteq\{1,\ldots,n\}$ we have
\[
  \det Q[I;\,1,\ldots,q]
  =\det(A R^{-1})[I;\,1,\ldots,q]
  =\Bigl(\prod_{r=1}^q R_{rr}^{-1}\Bigr)\det A[I;\,1,\ldots,q].
\]
By \lk{proposition.24.2.17}{Proposition\nobreakspace 24.2.17\null }, the initial-column minors of $A$ are positive, so the displayed formula makes $Q$ flag-positive.
\end{proof}

\begin{lemma}[Totally positive sandwiches]
\label{lem:ggray-flag-positive-sandwich}
Let $n\geq0$ and let $A,Q\in\mathrm{GL}^{>0}(\FlagR{n},\R^n)$ (\lk{definition.24.2.3}{Definition\nobreakspace 24.2.3\null }).
There exists $\rho_*\in(0,1)$ such that for every $\rho\in(0,\rho_*]$,
\[
  A D_\rho Q^{\mathsf T}\in\mathrm{GL}_n^{>0}
\]
(\lk{notation.24.2.8}{Notation\nobreakspace 24.2.8\null }).
\end{lemma}
\begin{proof}[prf:ggray-flag-positive-sandwich]
By \lk{convention.24.2.7}{Convention\nobreakspace 24.2.7\null }, the claim is vacuous for $n=0$ (taking, for instance, $\rho_*=\tfrac12$); assume $n\geq1$.
Fix $1\leq q\leq n$ and $q$-subsets $I,J\subseteq\{1,\ldots,n\}$.
Applying the Cauchy--Binet formula to $(A D_\rho)Q^{\mathsf T}$ yields the minor expansion
\[
  \det\bigl(A D_\rho Q^{\mathsf T}\bigr)[I;\,J]
  =\sum_{\abs{M}=q}\det A[I;\,M]\,\det Q[J;\,M]\,\rho^{\operatorname{wt}(M)},
  \qquad
  \operatorname{wt}(M):=\sum_{m\in M}m.
\]
Put $M_0:=\{1,\ldots,q\}$.
Every $q$-subset $M=\{m_1<\cdots<m_q\}\subseteq\{1,\ldots,n\}$ satisfies $m_r\geq r$ for every $1\leq r\leq q$, with equality for all $r$ if and only if $M=M_0$.
Hence $\operatorname{wt}(M)\geq\operatorname{wt}(M_0)+1$ for every $M\neq M_0$.
Dividing by $\rho^{\operatorname{wt}(M_0)}>0$ gives
\[
  \plainlim_{\rho\to0^+}\frac{\det(A D_\rho Q^{\mathsf T})[I;\,J]}{\rho^{\operatorname{wt}(M_0)}}
  =\det A[I;\,M_0]\,\det Q[J;\,M_0]>0,
\]
by \lk{proposition.24.2.17}{Proposition\nobreakspace 24.2.17\null } applied to $A$ and $Q$.
Since there are finitely many triples $(q,I,J)$, there exists $\rho_*\in(0,1)$ such that $\det(A D_\rho Q^{\mathsf T})[I;\,J]>0$ for every $\rho\in(0,\rho_*]$ and every triple $(q,I,J)$, giving $A D_\rho Q^{\mathsf T}\in\mathrm{GL}_n^{>0}$.
For $Q=A$, this Cauchy--Binet leading-weight argument is the proof of \cite[{Lemma~3.1}]{BK23}.
\end{proof}

\begin{lemma}[Alternating directions from a flag-positive orthogonal frame]
\label{lem:ggray-flag-positive-tail-cones}
Let $n\geq1$ and let $Q\in\mathrm{GL}^{>0}(\FlagR{n},\R^n)$ be orthogonal (\lk{definition.24.2.3}{Definition\nobreakspace 24.2.3\null }).
There exists $\varepsilon>0$ such that for every $1\leq q<n$ and every nonzero $v\in\R^n$ (\lk{convention.24.1.1}{Convention\nobreakspace 24.1.1\null }, \lk{definition.24.2.2}{Definition\nobreakspace 24.2.2\null }),
\[
  \norm{v_{\leq q}}_\infty\leq\varepsilon\norm{v_{>q}}_\infty
  \quad\Longrightarrow\quad
  \operatorname{var}(Qv)\geq q.
\]
\end{lemma}
\begin{proof}[prf:ggray-flag-positive-tail-cones]
If $n=1$, the condition $1\leq q<n$ is vacuous and $\varepsilon=1$ works.
Assume $n\geq2$, fix $1\leq q<n$, and let $Q^{\mathsf T}_{\leq q}$ be the $q\times n$ matrix formed by the first $q$ rows of $Q^{\mathsf T}$.
Because $Q^{\mathsf T}Q=\id_n$, a vector $w\in\R^n$ belongs to $Q\langle e_{q+1},\ldots,e_n\rangle$ if and only if $w\in\ker Q^{\mathsf T}_{\leq q}$.
The $q\times q$ minors of $Q^{\mathsf T}_{\leq q}$ are the initial-column minors $\det Q[I;\,1,\ldots,q]$ for $q$-subsets $I\subseteq\{1,\ldots,n\}$, which are strictly positive by \lk{proposition.24.2.17}{Proposition\nobreakspace 24.2.17\null }.
By \lk{section*.2718}{Lemma\nobreakspace 24.2.9\null \nobreakspace\textup{{\textup  {(ii)}}\null }}, every nonzero $w\in\ker Q^{\mathsf T}_{\leq q}$ satisfies $\operatorname{var}(w)\geq q$, and by \lk{section*.2720}{Lemma\nobreakspace 24.2.10\null \nobreakspace\textup{{\textup  {(i)}}\null }} the set $U_q=\{v\in\R^n:\operatorname{var}(Qv)\geq q\}$ is open in $\R^n$.

For every $\delta\geq0$, set
\[
  K_{q,\delta}=\bigl\{v\in\R^n:\norm{v}_\infty=1,\ \norm{v_{\leq q}}_\infty\leq\delta\norm{v_{>q}}_\infty\bigr\}.
\]
Each $K_{q,\delta}$ is compact, and the decreasing family of compact sets $K_{q,1/m}\setminus U_q$ ($m\geq1$) has intersection $K_{q,0}\setminus U_q=\varnothing$.
Hence there exists $\varepsilon_q>0$ such that $K_{q,\varepsilon_q}\subseteq U_q$.
Put $\varepsilon=\min_{1\leq q<n}\varepsilon_q>0$.
For every $1\leq q<n$ and every nonzero $v\in\R^n$ with $\norm{v_{\leq q}}_\infty\leq\varepsilon\norm{v_{>q}}_\infty$, the rescaled vector $v/\norm{v}_\infty$ lies in $K_{q,\varepsilon}\subseteq K_{q,\varepsilon_q}\subseteq U_q$.
Positive-scalar invariance of $\operatorname{var}$ (\lk{section*.2725}{Lemma\nobreakspace 24.2.11\null \nobreakspace\textup{{\textup  {(iii)}}\null }}) then gives $\operatorname{var}(Qv)=\operatorname{var}\bigl(Q(v/\norm{v}_\infty)\bigr)\geq q$.
\end{proof}

\begin{construction}[The QR frame sequence]
\label{con:ggray-qr-frames}
Let $n\geq0$, and let $\Pasc_n=Q_0 R$ be the QR factorization of the Pascal matrix $\Pasc_n$ (\lk{definition.24.2.19}{Definition\nobreakspace 24.2.19\null }, \lk{section*.2739}{Lemma\nobreakspace 24.2.21\null \nobreakspace\textup{{\textup  {(i)}}\null }}, \lk{lemma.24.2.32}{Lemma\nobreakspace 24.2.32\null }), with $Q_0\in\mathrm{GL}^{>0}(\FlagR{n},\R^n)$ orthogonal and $R\in\mathrm{Up}_n^{>0}$.
Fix $\rho_0\in(0,1)$ by \lk{lemma.24.2.33}{Lemma\nobreakspace 24.2.33\null } so that
\[
  M_0:=Q_0 D_{\rho_0}Q_0^{\mathsf T}\in\mathrm{GL}_n^{>0}
\]
(\lk{notation.24.2.8}{Notation\nobreakspace 24.2.8\null }).
For every integer $j\geq0$, define
\[
  h_j:=R^{-1}D_{\rho_0}^{-j}\in\mathrm{Up}_n^{>0},
  \qquad
  \operatorname{Fr}_j:=Q_0 D_{\rho_0}^{-j}=\Pasc_n h_j.
\]
All $\operatorname{Fr}_j$ have the same column flag as $\Pasc_n$, since $h_j$ is invertible and upper triangular.
The inverse frame $\operatorname{Fr}_j^{-1}=D_{\rho_0}^jQ_0^{\mathsf T}$ first applies the fixed orthogonal coordinates and then the anisotropic zoom $D_{\rho_0}^j$.
\end{construction}

\begin{lemma}[The QR frames are flag-positive]
\label{lem:ggray-qr-frames-positive}
Let $n\geq0$ and let $(\operatorname{Fr}_j,h_j)_{j\geq0}$ be the QR frame sequence of \lk{construction.24.2.35}{Construction\nobreakspace 24.2.35\null }.
Then for every $j\geq0$, we have $\operatorname{Fr}_j\in\mathrm{GL}^{>0}(\FlagR{n},\R^n)$ (\lk{definition.24.2.3}{Definition\nobreakspace 24.2.3\null }), and when $n\geq1$ the matrix $h_j$ is a linear PL flag homeomorphism of $\R^n$ (\lk{definition.13.2.3}{Definition\nobreakspace 13.2.3\null }).
\end{lemma}
\begin{proof}[prf:ggray-qr-frames-positive]
Since $h_j\in\mathrm{Up}_n^{>0}$, every minor of $\operatorname{Fr}_j=\Pasc_n h_j$ on the columns $1,\ldots,q$ is the corresponding minor of $\Pasc_n$ times $\prod_{r=1}^q(h_j)_{rr}>0$; hence $\operatorname{Fr}_j\in\mathrm{GL}^{>0}(\FlagR{n},\R^n)$ by \lk{section*.2739}{Lemma\nobreakspace 24.2.21\null \nobreakspace\textup{{\textup  {(i)}}\null }} and \lk{proposition.24.2.17}{Proposition\nobreakspace 24.2.17\null }.
When $n\geq1$, every matrix in $\mathrm{Up}_n^{>0}$ is upper triangular with positive diagonal entries, so each coordinate $(h_j x)_r=\sum_{m=r}^n (h_j)_{rm}x_m$ depends only on $x_{\geq r}$ and is strictly increasing and surjective in $x_r$; hence $h_j$ is a linear PL flag homeomorphism of $\R^n$ (\lk{definition.13.2.3}{Definition\nobreakspace 13.2.3\null }).
\end{proof}

\begin{lemma}[Consecutive QR frames differ by $M_0$]
\label{lem:ggray-qr-frames-nesting}
Let $n\geq0$ and let $(\operatorname{Fr}_j,M_0)$ be as in \lk{construction.24.2.35}{Construction\nobreakspace 24.2.35\null }.
For every $j\geq0$:
\begin{enumerate}[label=\textup{(\roman*)}]
  \item\ilb{item:ggray-qr-frames-nesting-ratio}
    $\operatorname{Fr}_j\operatorname{Fr}_{j+1}^{-1}=M_0\in\mathrm{GL}_n^{>0}$ and $\operatorname{Fr}_{j+1}\operatorname{Fr}_j^{-1}=M_0^{-1}$;
  \item\ilb{item:ggray-qr-frames-nesting-homotopy}
    for every $k\geq0$, every parameter polytope $P$, and $B=\DSt{k}\times P$,
    \[
      \operatorname{Fr}_j^{-1}\Past_{\mathrm{alt}}^+(\R^n\times B)
      \subseteq\operatorname{Fr}_{j+1}^{-1}\Past_{\mathrm{alt}}^+(\R^n\times B)
      \subseteq\Past_{\mathrm{tame}}^+(\FlagR{n}\times B)
    \]
    (\lk{notation.24.2.18}{Notation\nobreakspace 24.2.18\null }), and under $\operatorname{Fr}_j^{-1}$ and $\operatorname{Fr}_{j+1}^{-1}$ the first inclusion is $Z\mapsto M_0^{-1}Z$, which for $n\geq1$ is simplicially homotopic to $\id$ on $\Past_{\mathrm{alt}}^+(\R^n\times\DSt{k}\times\Delta^\bullet)$, naturally in $k\geq0$.
\end{enumerate}
\end{lemma}
\begin{proof}[prf:ggray-qr-frames-nesting]
Because $Q_0$ is orthogonal, $\operatorname{Fr}_j^{-1}=D_{\rho_0}^j Q_0^{\mathsf T}$ for every $j\geq0$, giving
\[
  \operatorname{Fr}_j\operatorname{Fr}_{j+1}^{-1}=Q_0 D_{\rho_0}^{-j} D_{\rho_0}^{j+1} Q_0^{\mathsf T}=Q_0 D_{\rho_0} Q_0^{\mathsf T}=M_0\in\mathrm{GL}_n^{>0},
  \qquad
  \operatorname{Fr}_{j+1}\operatorname{Fr}_j^{-1}=M_0^{-1}.
\]
This proves~\lk{section*.2758}{\textup{{\textup  {(i)}}\null }}.
For~\lk{section*.2759}{\textup{{\textup  {(ii)}}\null }}, by \lk{convention.24.2.7}{Convention\nobreakspace 24.2.7\null } we may assume $n\geq1$.
The right inclusion holds by \lk{lemma.24.2.36}{Lemma\nobreakspace 24.2.36\null } and \lk{section*.2734}{Theorem\nobreakspace 24.2.16\null \nobreakspace\textup{{\textup  {(ii)}}\null }}.
By \lk{corollary.24.2.22}{Corollary\nobreakspace 24.2.22\null }, $M_0^{-1}$ is a finite product of elementary factors.
By \lk{lemma.24.2.30}{Lemma\nobreakspace 24.2.30\null } at $\tau=1$, $M_0^{-1}Z\in\Past_{\mathrm{alt}}^+(\R^n\times B)$ for every $Z\in\Past_{\mathrm{alt}}^+(\R^n\times B)$, so $\operatorname{Fr}_j^{-1}Z=\operatorname{Fr}_{j+1}^{-1}(M_0^{-1}Z)$ yields the first inclusion and identifies it with $Z\mapsto M_0^{-1}Z$.
By \lk{corollary.24.2.31}{Corollary\nobreakspace 24.2.31\null }, $Z\mapsto M_0^{-1}Z$ is simplicially homotopic to $\id$ on $\Past_{\mathrm{alt}}^+(\R^n\times\DSt{k}\times\Delta^\bullet)$, naturally in $k$.
\end{proof}

\begin{proposition}[QR frames exhaust tame escape families]
\label{prop:ggray-qr-exhaustion}
Let $n\geq0$ and let $(\operatorname{Fr}_j,h_j)_{j\geq0}$ be the QR frame sequence of \lk{construction.24.2.35}{Construction\nobreakspace 24.2.35\null }.
\begin{enumerate}[label=\textup{(\roman*)}]
  \item\ilb{item:ggray-qr-exhaustion-uniform}
    For every $\Lambda\geq0$, there exists an integer $j_\Lambda\geq0$, depending only on $n$, $\rho_0$, and $\Lambda$, such that for every $k\geq0$, every parameter polytope $P$, $B=\DSt{k}\times P$, and every $X\in\Past_{\mathrm{tame},\Lambda}^+(\FlagR{n}\times B)$ (\lk{notation.24.1.13}{Notation\nobreakspace 24.1.13\null }),
    \[
      \operatorname{Fr}_{j_\Lambda}X=\Pasc_n h_{j_\Lambda}X\in\Past_{\mathrm{alt}}^+(\R^n\times B)
    \]
    (\lk{definition.24.2.4}{Definition\nobreakspace 24.2.4\null }, \lk{lemma.24.2.36}{Lemma\nobreakspace 24.2.36\null }).
  \item\ilb{item:ggray-qr-exhaustion-union}
    For every $k\geq0$, every parameter polytope $P$, and $B=\DSt{k}\times P$,
    \[
      \Past_{\mathrm{tame}}^+(\FlagR{n}\times B)=\bigcup_{j\geq0}\operatorname{Fr}_j^{-1}\Past_{\mathrm{alt}}^+(\R^n\times B)
    \]
    (\lk{notation.24.2.18}{Notation\nobreakspace 24.2.18\null }).
\end{enumerate}
\end{proposition}
\begin{proof}[prf:ggray-qr-exhaustion]
By \lk{convention.24.2.7}{Convention\nobreakspace 24.2.7\null }, we may assume $n\geq1$.

\emph{Assertion~\lk{section*.2761}{\textup{{\textup  {(i)}}\null }}.}
Fix $\Lambda\geq0$, let $\varepsilon>0$ be the constant of \lk{lemma.24.2.34}{Lemma\nobreakspace 24.2.34\null } for $Q_0$, and choose $j_\Lambda\geq0$, depending only on $n$, $\rho_0$, and $\Lambda$, such that $\rho_0^{j_\Lambda}\Lambda\leq\varepsilon$.
Fix $k\geq0$, a parameter polytope $P$, $B=\DSt{k}\times P$, and $X\in\Past_{\mathrm{tame},\Lambda}^+(\FlagR{n}\times B)$, and set $Z:=\operatorname{Fr}_{j_\Lambda}X$.
By \lk{corollary.13.4.44}{Corollary\nobreakspace 13.4.44\null }, $X$ is a substratification of $\R^n\times B$.
Hence so is $Z$ (\lk{section*.1383}{Lemma\nobreakspace 13.3.3\null \nobreakspace\textup{{\textup  {(iii)}}\null }}), and its component-refined fibres $Z_b=\operatorname{Fr}_{j_\Lambda}(i_b^*X)$ are finite polyhedral (\lk{section*.1384}{Lemma\nobreakspace 13.3.3\null \nobreakspace\textup{{\textup  {(iv)}}\null }}, \lk{definition.24.1.2}{Definition\nobreakspace 24.1.2\null }).

Let $S$ be a row of $B$, let $e\in\R^n\times S$, and let $\varphi\colon V\times\Cone(L)\xrightarrow{\cong}X_S|_O$ be a row chart at $e$ with slopes at most $\Lambda$ (\lk{definition.24.1.12}{Definition\nobreakspace 24.1.12\null }), of spatial dimension $n-q$.
Composing $\varphi$ with $\operatorname{Fr}_{j_\Lambda}\times\id_S$ gives a conical chart $\psi=(\operatorname{Fr}_{j_\Lambda}\times\id_S)\circ\varphi$ of $Z_S$ at $(\operatorname{Fr}_{j_\Lambda}\times\id_S)(e)$ whose leaves are $\ell^\psi_{c,\beta}=\operatorname{Fr}_{j_\Lambda}(\ell^\varphi_{c,\beta})$.
Every nonzero chord of $\ell^\psi_{c,\beta}$ has the form $\operatorname{Fr}_{j_\Lambda}u$ for a nonzero chord $u\in\R^n$ of $\ell^\varphi_{c,\beta}$.
If $q=0$, then $\overline{\operatorname{var}}(\operatorname{Fr}_{j_\Lambda}u)\geq0$; if $q=n$, then $\ell^\varphi_{c,\beta}$ has at most one point and hence no nonzero chords.
If $1\leq q<n$, set $v:=D_{\rho_0}^{-j_\Lambda}u\neq0$.
Because $0<\rho_0<1$ and $j_\Lambda\geq0$, we have $\rho_0^{-r j_\Lambda}\leq\rho_0^{-q j_\Lambda}$ for $1\leq r\leq q$ and $\rho_0^{-r j_\Lambda}\geq\rho_0^{-(q+1)j_\Lambda}$ for $q+1\leq r\leq n$, whence
\[
  \norm{v_{\leq q}}_\infty
  \leq\rho_0^{-q j_\Lambda}\norm{u_{\leq q}}_\infty
  \leq\rho_0^{-q j_\Lambda}\Lambda\norm{u_{>q}}_\infty
  \leq\rho_0^{-q j_\Lambda}\Lambda\cdot\rho_0^{(q+1)j_\Lambda}\norm{v_{>q}}_\infty
  =\rho_0^{j_\Lambda}\Lambda\norm{v_{>q}}_\infty
  \leq\varepsilon\norm{v_{>q}}_\infty.
\]
By \lk{lemma.24.2.34}{Lemma\nobreakspace 24.2.34\null }, $\overline{\operatorname{var}}(\operatorname{Fr}_{j_\Lambda}u)=\overline{\operatorname{var}}(Q_0 v)\geq\operatorname{var}(Q_0 v)\geq q$.
Thus every leaf $\ell^\psi_{c,\beta}$ is $q$-alternating, so $\psi$ is an alternating chart of $Z_S$.
Since $\operatorname{Fr}_{j_\Lambda}\times\id_S$ is surjective, $Z_S$ has an alternating chart at every point, and $Z$ is an alternating family over $B$ (\lk{definition.24.2.4}{Definition\nobreakspace 24.2.4\null }).
Because $\operatorname{Fr}_{j_\Lambda}\in\mathrm{GL}^{>0}(\FlagR{n},\R^n)$ (\lk{lemma.24.2.36}{Lemma\nobreakspace 24.2.36\null }) and $\operatorname{Fr}_{j_\Lambda}^{-1}Z=X\in\Past_{\mathrm{tame}}^+(\FlagR{n}\times B)$, \lk{section*.2734}{Theorem\nobreakspace 24.2.16\null \nobreakspace\textup{{\textup  {(ii)}}\null }} gives $Z=\operatorname{Fr}_{j_\Lambda}X\in\Past_{\mathrm{alt}}^+(\R^n\times B)$.

\emph{Assertion~\lk{section*.2762}{\textup{{\textup  {(ii)}}\null }}.}
Every $\operatorname{Fr}_j^{-1}\Past_{\mathrm{alt}}^+(\R^n\times B)$ lies in $\Past_{\mathrm{tame}}^+(\FlagR{n}\times B)$ by \lk{section*.2759}{Lemma\nobreakspace 24.2.37\null \nobreakspace\textup{{\textup  {(ii)}}\null }}.
Conversely, every $X\in\Past_{\mathrm{tame}}^+(\FlagR{n}\times B)$ lies in $\Past_{\mathrm{tame},\Lambda}^+(\FlagR{n}\times B)$ for some $\Lambda\geq0$, hence in $\operatorname{Fr}_{j_\Lambda}^{-1}\Past_{\mathrm{alt}}^+(\R^n\times B)$ by~\lk{section*.2761}{\textup{{\textup  {(i)}}\null }}.
\end{proof}

\begin{lemma}[QR frames absorb flag-positive matrices]
\label{lem:ggray-qr-absorption}
Let $n\geq0$, let $(\operatorname{Fr}_j)_{j\geq0}$ be the QR frame sequence of \lk{construction.24.2.35}{Construction\nobreakspace 24.2.35\null }, and let $A\in\mathrm{GL}^{>0}(\FlagR{n},\R^n)$ (\lk{definition.24.2.3}{Definition\nobreakspace 24.2.3\null }).
There exists $j_0\geq0$ such that $A\operatorname{Fr}_j^{-1}\in\mathrm{GL}_n^{>0}$ for every $j\geq j_0$ (\lk{notation.24.2.8}{Notation\nobreakspace 24.2.8\null }).
\end{lemma}
\begin{proof}[prf:ggray-qr-absorption]
Let $\rho_*\in(0,1)$ be given for $(A,Q_0)$ by \lk{lemma.24.2.33}{Lemma\nobreakspace 24.2.33\null }.
Choose $j_0\geq1$ with $\rho_0^{j_0}\leq\rho_*$.
For every $j\geq j_0$, we have $\rho_0^j\in(0,\rho_*]$ and $D_{\rho_0}^j=D_{\rho_0^j}$, so
\[
  A\operatorname{Fr}_j^{-1}=A D_{\rho_0}^j Q_0^{\mathsf T}=A D_{\rho_0^j}Q_0^{\mathsf T}\in\mathrm{GL}_n^{>0}.
\]
\end{proof}

\begin{corollary}[A common QR frame for finitely many families and frames]
\label{cor:ggray-simultaneous-frame}
Let $n\geq0$, let $(\operatorname{Fr}_j)_{j\geq0}$ be the QR frame sequence of \lk{construction.24.2.35}{Construction\nobreakspace 24.2.35\null }, let $s'\geq0$, and for each $1\leq t\leq s'$ let $k_t\geq0$, let $P_t$ be a parameter polytope, put $B_t=\DSt{k_t}\times P_t$, and let $X_t\in\Past_{\mathrm{tame}}^+(\FlagR{n}\times B_t)$; let $\mathcal F\subseteq\mathrm{GL}^{>0}(\FlagR{n},\R^n)$ be finite.
Then there exists $J\geq0$ such that, for every $j\geq J$, we have $\operatorname{Fr}_j X_t\in\Past_{\mathrm{alt}}^+(\R^n\times B_t)$ for every $1\leq t\leq s'$ and $A\operatorname{Fr}_j^{-1}\in\mathrm{GL}_n^{>0}$ for every $A\in\mathcal F$.
\end{corollary}
\begin{proof}[prf:ggray-simultaneous-frame]
For each $1\leq t\leq s'$, choose $\Lambda_t\geq0$ with $X_t\in\Past_{\mathrm{tame},\Lambda_t}^+(\FlagR{n}\times B_t)$.
Put $\Lambda:=\max(\{0\}\cup\{\Lambda_1,\ldots,\Lambda_{s'}\})$, let $j_\Lambda\geq0$ be given by \lk{section*.2761}{Proposition\nobreakspace 24.2.38\null \nobreakspace\textup{{\textup  {(i)}}\null }}, and for each $A\in\mathcal F$ let $j_0(A)\geq0$ be given by \lk{lemma.24.2.39}{Lemma\nobreakspace 24.2.39\null }.
Set $J:=\max(\{j_\Lambda\}\cup\{j_0(A):A\in\mathcal F\})$, and fix $j\geq J$.
Then \lk{lemma.24.2.39}{Lemma\nobreakspace 24.2.39\null } gives $A\operatorname{Fr}_j^{-1}\in\mathrm{GL}_n^{>0}$ for every $A\in\mathcal F$, while \lk{section*.2761}{Proposition\nobreakspace 24.2.38\null \nobreakspace\textup{{\textup  {(i)}}\null }} and \lk{section*.2759}{Lemma\nobreakspace 24.2.37\null \nobreakspace\textup{{\textup  {(ii)}}\null }} give $X_t\in\operatorname{Fr}_{j_\Lambda}^{-1}\Past_{\mathrm{alt}}^+(\R^n\times B_t)\subseteq\operatorname{Fr}_j^{-1}\Past_{\mathrm{alt}}^+(\R^n\times B_t)$ and hence $\operatorname{Fr}_j X_t\in\Past_{\mathrm{alt}}^+(\R^n\times B_t)$ for every $1\leq t\leq s'$.
\end{proof}

\begin{theorem}[Fixed-frame equivalence]
\label{thm:ggray-tp-contractible}
Let $n,k\geq0$ (\lk{definition.24.2.3}{Definition\nobreakspace 24.2.3\null }, \lk{notation.24.2.25}{Notation\nobreakspace 24.2.25\null }).
For every $A\in\mathrm{GL}^{>0}(\FlagR{n},\R^n)$, the map
\[
  A^{-1}\colon\Past_{\mathrm{alt}}^+(\R^n)_k\longrightarrow\Past_{\mathrm{tame}}^+(\FlagR{n})_k
\]
is a weak homotopy equivalence.
Moreover, for all $A,A'\in\mathrm{GL}^{>0}(\FlagR{n},\R^n)$, the maps $A^{-1}$ and $(A')^{-1}$ are homotopic naturally in $k\geq0$.
\end{theorem}
\begin{proof}[prf:ggray-tp-contractible]
By \lk{convention.24.2.7}{Convention\nobreakspace 24.2.7\null }, we may assume $n\geq1$.
Let $(\operatorname{Fr}_j)_{j\geq0}$ be the QR frame sequence of \lk{construction.24.2.35}{Construction\nobreakspace 24.2.35\null }.

\emph{Step~1: every $\operatorname{Fr}_{j_0}^{-1}\colon\Past_{\mathrm{alt}}^+(\R^n)_k\to\Past_{\mathrm{tame}}^+(\FlagR{n})_k$ is a weak homotopy equivalence.}
For every $j\geq0$, set $\mathcal C_j:=\operatorname{Fr}_j^{-1}\Past_{\mathrm{alt}}^+(\R^n\times\DSt{k}\times\Delta^\bullet)$.
By \lk{section*.2759}{Lemma\nobreakspace 24.2.37\null \nobreakspace\textup{{\textup  {(ii)}}\null }} and \lk{section*.2762}{Proposition\nobreakspace 24.2.38\null \nobreakspace\textup{{\textup  {(ii)}}\null }}, $\mathcal C_0\hookrightarrow\mathcal C_1\hookrightarrow\cdots$ is an increasing sequence of simplicial subsets with union $\Past_{\mathrm{tame}}^+(\FlagR{n}\times\DSt{k}\times\Delta^\bullet)$, and every inclusion $\mathcal C_j\hookrightarrow\mathcal C_{j+1}$ becomes a homotopy equivalence (hence a weak equivalence) after realization.
By \lk{proposition.A.9.2}{Proposition\nobreakspace A.9.2\null }, for every $j_0\geq0$ the inclusion $\mathcal C_{j_0}\hookrightarrow\Past_{\mathrm{tame}}^+(\FlagR{n}\times\DSt{k}\times\Delta^\bullet)$ is a weak equivalence.
Composing with the isomorphism $\operatorname{Fr}_{j_0}^{-1}$ and realizing shows that $\operatorname{Fr}_{j_0}^{-1}\colon\Past_{\mathrm{alt}}^+(\R^n)_k\to\Past_{\mathrm{tame}}^+(\FlagR{n})_k$ is a weak homotopy equivalence.

\emph{Step~2: weak equivalence and natural homotopy independence for all flag-positive frames.}
Let $A\in\mathrm{GL}^{>0}(\FlagR{n},\R^n)$, and choose $j\geq0$ with $Q_A:=A\operatorname{Fr}_j^{-1}\in\mathrm{GL}_n^{>0}$ by \lk{lemma.24.2.39}{Lemma\nobreakspace 24.2.39\null }.
By \lk{corollary.24.2.22}{Corollary\nobreakspace 24.2.22\null }, $Q_A^{-1}=\operatorname{Fr}_j A^{-1}$ is a finite product of elementary factors.
By \lk{corollary.24.2.31}{Corollary\nobreakspace 24.2.31\null }, there is a simplicial homotopy $\id\simeq Q_A^{-1}$ on $\Past_{\mathrm{alt}}^+(\R^n\times\DSt{k}\times\Delta^\bullet)$, natural in $k$.
Postcomposing with $\operatorname{Fr}_j^{-1}$ gives a simplicial homotopy $\operatorname{Fr}_j^{-1}\simeq\operatorname{Fr}_j^{-1}\circ Q_A^{-1}=A^{-1}$, natural in $k$.
Since $\operatorname{Fr}_j^{-1}$ is a weak homotopy equivalence by Step~1, so is $A^{-1}$.
Finally, given $A,A'\in\mathrm{GL}^{>0}(\FlagR{n},\R^n)$, applying \lk{corollary.24.2.40}{Corollary\nobreakspace 24.2.40\null } to $\mathcal F=\{A,A'\}$ yields $j'\geq0$ with $A\operatorname{Fr}_{j'}^{-1},A'\operatorname{Fr}_{j'}^{-1}\in\mathrm{GL}_n^{>0}$, so the two clamping homotopies yield $A^{-1}\simeq\operatorname{Fr}_{j'}^{-1}\simeq(A')^{-1}$, naturally in $k$.
\end{proof}

\section{Stabilization}\label{sec:ggray-bar-stabilization}

Ordered coordinate insertions make alternating escape families a functor from $\Delta_{+,\inj}$ to bisimplicial sets, and $(\iota_!Z_1)\otimes(\kappa_!Z_2)=(\kappa\oplus\iota)_!(Z_1\otimes Z_2)$ (\lk{proposition.24.3.6}{Proposition\nobreakspace 24.3.6\null }).
Median families join adjacent insertions (\lk{proposition.24.3.7}{Proposition\nobreakspace 24.3.7\null }).
In Pascal coordinates, for all $0\leq n\leq m$ and every partition $Z$, last-coordinate stabilization is strict: $\Pasc_m^{-1}(Z\times\R^{m-n})=\Pasc_n^{-1}Z\times\R^{m-n}$ (\lk{theorem.24.3.8}{Theorem\nobreakspace 24.3.8\null }).
A zigzag of levelwise weak homotopy equivalences with last arrow $\Pasc_\infty^{-1}=\colim_n\Pasc_n^{-1}\colon\colim_n\Past_{\mathrm{alt}}^+(\R^n)\to\colim_n\Past_{\mathrm{tame}}^+(\FlagR{n})$ relates the stable alternating monoid $\Past_{\mathrm{alt}}^+(\R^\omega)$ to $\colim_n\Past_{\mathrm{tame}}^+(\FlagR{n})$ (\lk{theorem.24.3.14}{Theorem\nobreakspace 24.3.14\null }).

\begin{lemma}[Stabilization of tame escape families]
\label{lem:ggray-stabilization-tame}
Let $n,k\geq0$, let $P$ be a parameter polytope, put $B=\DSt{k}\times P$, and let $\Lambda\geq0$.
If $X\in\Past_{\mathrm{tame},\Lambda}^+(\FlagR{n}\times B)$ (\lk{notation.24.1.13}{Notation\nobreakspace 24.1.13\null }), then $X\times\R\in\Past_{\mathrm{tame},\Lambda}^+(\FlagR{n+1}\times B)$, with the new coordinate last.
This defines an injective map of bisimplicial sets $-\times\R\colon\Past_{\mathrm{tame}}^+(\FlagR{n}\times\DSt{\bullet}\times\Delta^\bullet)\hookrightarrow\Past_{\mathrm{tame}}^+(\FlagR{n+1}\times\DSt{\bullet}\times\Delta^\bullet)$.
\end{lemma}
\begin{proof}[prf:ggray-stabilization-tame]
Since $X\in\PLStrat$ (\lk{corollary.13.4.44}{Corollary\nobreakspace 13.4.44\null }), \lk{proposition.11.4.3}{Proposition\nobreakspace 11.4.3\null } shows that $X\times\R$ is a substratification of $\R^{n+1}\times B$.
Crossing a slope-$\leq\Lambda$ row chart $\varphi$ of $X_S$ of spatial dimension $a$ with $\id_\R$ yields a slope-$\leq\Lambda$ row chart of $(X\times\R)_S$ of spatial dimension $a+1$; for $n=0$, $X=\GlobeR{0}{0}\times B$ (\lk{convention.24.2.7}{Convention\nobreakspace 24.2.7\null }) and $X\times\R=\GlobeR{0}{1}\times B$ is $0$-tame.
Hence $X\times\R$ is a $\Lambda$-tame flagged-stratified family (\lk{corollary.13.4.44}{Corollary\nobreakspace 13.4.44\null }, \lk{definition.24.1.12}{Definition\nobreakspace 24.1.12\null }) with finite polyhedral fibres $(X\times\R)_b=X_b\times\R$ (\lk{definition.24.1.2}{Definition\nobreakspace 24.1.2\null }).
By \lk{lemma.24.1.22}{Lemma\nobreakspace 24.1.22\null }, $X\to B$ has normalized rowwise products, so $X\times\R\to B$ has normalized rowwise products (\lk{section*.2705}{Lemma\nobreakspace 24.1.21\null \nobreakspace\textup{{\textup  {(iv)}}\null }}); applying \lk{lemma.24.1.22}{Lemma\nobreakspace 24.1.22\null } again gives $X\times\R\in\Past_{\mathrm{tame},\Lambda}^+(\FlagR{n+1}\times B)$.
Intersecting with $\{x_{n+1}=0\}$ recovers $X$ from $X\times\R$, which proves injectivity.
Compatibility with base change follows from \lk{section*.1382}{Lemma\nobreakspace 13.3.3\null \nobreakspace\textup{{\textup  {(ii)}}\null }} and \lk{section*.1384}{Lemma\nobreakspace 13.3.3\null \nobreakspace\textup{{\textup  {(iv)}}\null }}.
\end{proof}

\begin{notation}[Ordered injections]
\label{not:ggray-ordered-injections}
Let $\Delta_{+,\inj}$ be the category of finite ordinals $\underline{n}=\{1,\ldots,n\}$ ($n\geq0$, $\underline{0}=\varnothing$) and strictly increasing maps, equipped with the strictly associative ordinal sum $\oplus$ (unit $\underline{0}$).
\begin{enumerate}[label=\textup{(\arabic*)}]
  \item\ilb{item:ggray-ordered-injections-projections} For $\iota\colon\underline{n}\to\underline{n'}$ in $\Delta_{+,\inj}$, define
  \[
    \pi_\iota\colon\R^{n'}\longrightarrow\R^n,
    \qquad \pi_\iota(z')=(z'_{\iota(1)},\ldots,z'_{\iota(n)}).
  \]
  \item\ilb{item:ggray-ordered-injections-cofaces} For $n\geq0$ and $1\leq j\leq n+1$, let $\delta^n_j\colon\underline{n}\to\underline{n+1}$ be the injection missing $j$.
  For $0\leq n\leq m$, let $\sigma_{nm}\colon\underline{n}\to\underline{m}$, $r\mapsto r$, be the initial-segment inclusion.
  \item\ilb{item:ggray-ordered-injections-doubling} For $n\geq1$, $1\leq j\leq n$, and $\iota\colon\underline{n}\to\underline{n'}$ in $\Delta_{+,\inj}$ with $\iota(j)=j'$, define $\iota^+\colon\underline{n+1}\to\underline{n'+1}$ in $\Delta_{+,\inj}$ by
  \[
    \iota^+(r)=
    \left\{\begin{equations*}[l'l][t]
      \iota(r), & 1\leq r\leq j,\\
      j'+1, & r=j+1,\\
      \iota(r-1)+1, & j+2\leq r\leq n+1.
    \end{equations*}\right.
  \]
\end{enumerate}
\end{notation}

\begin{construction}[Coordinate insertions]
\label{con:ggray-coordinate-insertions}
Let $k\geq0$, let $P$ be a parameter polytope, put $B=\DSt{k}\times P$, let $\iota\colon\underline{n}\to\underline{n'}$ be in $\Delta_{+,\inj}$ (\lk{notation.24.3.2}{Notation\nobreakspace 24.3.2\null }), and let $Z$ be a partition of $\R^n\times B$.
Define the \emph{coordinate insertion} of $Z$ along $\iota$ to be the partition of $\R^{n'}\times B$ given by
\[
  \iota_!Z=\bigl\{(\pi_\iota\times\id_B)^{-1}(F):F\in Z\bigr\}.
\]
For $0\leq n\leq m$, write $Z\times\R^{m-n}:=(\sigma_{nm})_!Z$ for the partition of $\R^m\times B$ placing the $m-n$ new spatial coordinates last, whose members are the sets $F\times_B\R^{m-n}=\{(y,u,b)\in\R^n\times\R^{m-n}\times B:(y,b)\in F\}$ ($F\in Z$).
\end{construction}

\begin{construction}[Median maps and median families]
\label{con:ggray-median-families}
Let $k\geq0$, let $P$ be a parameter polytope, put $B=\DSt{k}\times P$, and let $\varrho$ and $\clamp_I$ be as in \lk{convention.24.1.1}{Convention\nobreakspace 24.1.1\null }.
\begin{enumerate}[label=\textup{(\arabic*)}]
  \item\ilb{item:ggray-median-families-median-map} For $\rho\in[0,\infty)$, define the \emph{median map} by
  \[
    \operatorname{med}_\rho\colon\R^2\longrightarrow\R,
    \qquad \operatorname{med}_\rho(s,t)=\clamp_{[s-\rho,\,s+\rho]}(t),
    \qquad \operatorname{med}_\infty(s,t)=t.
  \]
  \item\ilb{item:ggray-median-families-homotopy} For $n\geq1$, $1\leq j\leq n$, and $\tau\in[0,1]$, define
  \begin{equations*}[rL]
    \Med_{j,\tau}\colon\R^{n+1}&\longrightarrow\R^n,\\
    (u_1,\ldots,u_{n+1})&\longmapsto
    \bigl(u_1,\ldots,u_{j-1},\,\operatorname{med}_{\varrho(\tau)}(u_j,u_{j+1}),\,u_{j+2},\ldots,u_{n+1}\bigr).
  \end{equations*}
  For a partition $Z$ of $\R^n\times B$, the \emph{median family} $\mathfrak M_j(Z)$ is the partition of $\R^{n+1}\times B\times[0,1]$ into the sets
  \[
    \bigl\{(u,\beta,\tau):(\Med_{j,\tau}(u),\beta)\in F\bigr\},
    \qquad F\in Z.
  \]
\end{enumerate}
\end{construction}

\begin{lemma}[Properties of the median map]
\label{lem:ggray-median-map}
Let $\rho\in[0,\infty]$ and let $\operatorname{med}_\rho\colon\R^2\to\R$ be the median map of \lk{construction.24.3.4}{Construction\nobreakspace 24.3.4\null }.
\begin{enumerate}[label=\textup{(\roman*)}]
  \item\ilb{item:ggray-median-map-shift}
    For all $s,t\in\R$,
    \[
      \operatorname{med}_\rho(s,t)=s+\clamp_\rho(t-s).
    \]
    In particular, $\operatorname{med}_\rho(s,t)$ is continuous on $\R^2\times[0,\infty]$, PL on $\R^2\times[0,\infty)$, and nondecreasing in $s$ and $t$, with $\operatorname{med}_0(s,t)=s$ and $\operatorname{med}_\rho(s,t)=t$ whenever $\abs{t-s}\leq\rho$.
  \item\ilb{item:ggray-median-map-increments}
    For all $(s,t),(s',t')\in\R^2$, there exist $\alpha,\gamma\geq0$ such that
    \[
      \operatorname{med}_\rho(s,t)-\operatorname{med}_\rho(s',t')=\alpha(s-s')+\gamma(t-t').
    \]
    Moreover, if $\operatorname{med}_\rho(s,t)=\operatorname{med}_\rho(s',t')$, then $(s-s')(t-t')\leq0$.
  \item\ilb{item:ggray-median-map-inverse}
    The map $\Phi_\rho\colon\R^2\to\R^2$, $\Phi_\rho(s,t)=(\operatorname{med}_\rho(s,t),\,t-s)$, is a bijection with two-sided inverse
    \[
      \Phi_\rho^{-1}(w,d)=\bigl(w-\clamp_\rho(d),\;w+d-\clamp_\rho(d)\bigr).
    \]
\end{enumerate}
\end{lemma}
\begin{proof}[prf:ggray-median-map]
\emph{Assertion~\lk{section*.2773}{\textup{{\textup  {(i)}}\null }}.}
For $\rho\in[0,\infty)$, $\clamp_{[s-\rho,s+\rho]}(t)=\max\{s-\rho,\min\{s+\rho,t\}\}=s+\max\{-\rho,\min\{\rho,t-s\}\}=s+\clamp_\rho(t-s)$, and for $\rho=\infty$ both sides equal $t$.
The formula $\max\{s-\rho,\min\{s+\rho,t\}\}$ shows that $\operatorname{med}_\rho$ is PL on $\R^2\times[0,\infty)$ and nondecreasing in $s$ and $t$, with $\operatorname{med}_0(s,t)=s$ and $\operatorname{med}_\rho(s,t)=t$ whenever $\abs{t-s}\leq\rho$; continuity at $\rho=\infty$ follows because $\operatorname{med}_\rho(s,t)=t$ on $\{\rho\geq\abs{t-s}\}$.

\emph{Assertion~\lk{section*.2775}{\textup{{\textup  {(iii)}}\null }}.}
By~\lk{section*.2773}{\textup{{\textup  {(i)}}\null }}, setting $w=\operatorname{med}_\rho(s,t)$ and $d=t-s$ gives $w=s+\clamp_\rho(d)$, whence $s=w-\clamp_\rho(d)$ and $t=s+d=w+d-\clamp_\rho(d)$.
Conversely, for $(s,t)=\Phi_\rho^{-1}(w,d)$ we have $t-s=d$ and $\operatorname{med}_\rho(s,t)=s+\clamp_\rho(d)=w$.

\emph{Assertion~\lk{section*.2774}{\textup{{\textup  {(ii)}}\null }}.}
Writing $\operatorname{med}_\rho(s,t)-\operatorname{med}_\rho(s',t')=(\operatorname{med}_\rho(s,t)-\operatorname{med}_\rho(s',t))+(\operatorname{med}_\rho(s',t)-\operatorname{med}_\rho(s',t'))$, monotonicity in each coordinate gives $\alpha,\gamma\geq0$ with $\operatorname{med}_\rho(s,t)-\operatorname{med}_\rho(s',t')=\alpha(s-s')+\gamma(t-t')$.
If $\operatorname{med}_\rho(s,t)=w=\operatorname{med}_\rho(s',t')$, put $d=t-s$ and $d'=t'-s'$; then~\lk{section*.2775}{\textup{{\textup  {(iii)}}\null }} gives
\[
  s-s'=-\bigl(\clamp_\rho(d)-\clamp_\rho(d')\bigr),
  \qquad
  t-t'=\bigl(d-\clamp_\rho(d)\bigr)-\bigl(d'-\clamp_\rho(d')\bigr).
\]
Because both $d\mapsto\clamp_\rho(d)$ and $d\mapsto d-\clamp_\rho(d)$ are nondecreasing on $\R$, the two right-hand factors have opposite weak signs, so $(s-s')(t-t')\leq0$.
\end{proof}

\begin{proposition}[Coordinate insertions and the reversed ordinal sum]
\label{prop:ggray-insertion-functor}
Let $k\geq0$, let $P$ be a parameter polytope, and put $B=\DSt{k}\times P$ (\lk{notation.24.3.2}{Notation\nobreakspace 24.3.2\null }, \lk{construction.24.3.3}{Construction\nobreakspace 24.3.3\null }).
\begin{enumerate}[label=\textup{(\roman*)}]
  \item\ilb{item:ggray-insertion-functor-functoriality}
    Each $\iota_!$ maps $\Past_{\mathrm{alt}}^+(\R^n\times B)$ injectively into $\Past_{\mathrm{alt}}^+(\R^{n'}\times B)$, commutes strictly with base change, and satisfies $(\iota'\circ\iota)_!=\iota'_!\circ\iota_!$, making $\underline{n}\mapsto\Past_{\mathrm{alt}}^+(\R^n\times\DSt{\bullet}\times\Delta^\bullet)$ a functor from $\Delta_{+,\inj}$ to bisimplicial sets.
  \item\ilb{item:ggray-insertion-functor-tensor-products}
    For all $\iota\colon\underline{a}\to\underline{a'}$, $\kappa\colon\underline{b}\to\underline{b'}$, $Z_1\in\Past_{\mathrm{alt}}^+(\R^a\times B)$, and $Z_2\in\Past_{\mathrm{alt}}^+(\R^b\times B)$,
    \[
      (\iota_!Z_1)\otimes(\kappa_!Z_2)=(\kappa\oplus\iota)_!(Z_1\otimes Z_2)
    \]
    (\lk{notation.24.2.26}{Notation\nobreakspace 24.2.26\null }).
  \item\ilb{item:ggray-insertion-functor-boundary-products}
    For every $n\geq0$ and every $Z\in\Past_{\mathrm{alt}}^+(\R^n\times B)$,
    \[
      (\delta^n_{n+1})_!Z=Z\times\R=\GlobeR{0}{1}\otimes Z,
      \qquad
      (\delta^n_1)_!Z=\R\times Z=Z\otimes\GlobeR{0}{1}.
    \]
\end{enumerate}
\end{proposition}
\begin{proof}[prf:ggray-insertion-functor]
\emph{Assertion~\lk{section*.2777}{\textup{{\textup  {(i)}}\null }}.}
Fix $\iota\colon\underline{n}\to\underline{n'}$ in $\Delta_{+,\inj}$, let $\kappa\colon\underline{n'-n}\to\underline{n'}$ be the strictly increasing map onto $\underline{n'}\setminus\iota(\underline{n})$, and let $\Pi\colon\R^{n'}\xrightarrow{\cong}\R^n\times\R^{n'-n}$, $\Pi(x)=(\pi_\iota x,\pi_\kappa x)$, be the induced coordinate permutation.
Fix $Z\in\Past_{\mathrm{alt}}^+(\R^n\times B)$; then $\iota_!Z=(\Pi\times\id_B)^*(Z\times\R^{n'-n})$.
If $n=0$, then $Z=\GlobeR{0}{0}\times B$ (\lk{convention.24.2.7}{Convention\nobreakspace 24.2.7\null }), and $\iota_!Z$ is the partition of $\R^{n'}\times B$ into the sets $\R^{n'}\times S$ ($S$ a row of $B$), which lies in $\Past_{\mathrm{alt}}^+(\R^{n'}\times B)$ (\lk{proposition.11.4.3}{Proposition\nobreakspace 11.4.3\null }, \lk{definition.24.2.4}{Definition\nobreakspace 24.2.4\null }).

Assume now that $n\geq1$.
Since $Z\times\R^{n'-n}$ is a substratification of $\R^n\times\R^{n'-n}\times B$ (\lk{proposition.11.4.3}{Proposition\nobreakspace 11.4.3\null }), $\iota_!Z=(\Pi\times\id_B)^*(Z\times\R^{n'-n})$ is a substratification of $\R^{n'}\times B$ (\lk{section*.1383}{Lemma\nobreakspace 13.3.3\null \nobreakspace\textup{{\textup  {(iii)}}\null }}) with normalized rowwise products (\lk{lemma.24.1.21}{Lemma\nobreakspace 24.1.21\null }\lk{section*.2703}{\textup{{\textup  {(ii)}}\null }}, \lk{section*.2705}{\textup{{\textup  {(iv)}}\null }}).
For every $\beta\in B$, if $C_1,\ldots,C_t$ is a finite partition of $\R^n$ into relatively open convex polyhedra refining $Z_\beta$ (\lk{definition.24.1.2}{Definition\nobreakspace 24.1.2\null }), then $\pi_\iota^{-1}(C_1),\ldots,\pi_\iota^{-1}(C_t)$ form a finite partition of $\R^{n'}$ into relatively open convex polyhedra refining $(\iota_!Z)_\beta=\{\pi_\iota^{-1}(F):F\in Z_\beta\}$.
Over each row $S$ of $B$, crossing an alternating chart $\varphi\colon V\times\Cone(L)\xrightarrow{\cong}Z_S|_O$ ($V\subseteq\R^i\times S$, codimension $q=n-i$) with $\id_{\R^{n'-n}}$ and pulling back along $\Pi\times\id_S$ yields a conical chart $\varphi'$ of $(\iota_!Z)_S$ of spatial dimension $i+n'-n$ (codimension $n'-(i+n'-n)=q$) whose leaf over $(c,\beta)$ is $\pi_\iota^{-1}(\ell^\varphi_{c,\beta})$.
Every nonzero chord $u\in\R^{n'}$ of $\pi_\iota^{-1}(\ell^\varphi_{c,\beta})$ satisfies $\overline{\operatorname{var}}(u)\geq\overline{\operatorname{var}}(\pi_\iota u)\geq q$ if $\pi_\iota u\neq0$ and $\overline{\operatorname{var}}(u)\geq n\geq q$ if $\pi_\iota u=0$, by \lk{section*.2726}{Lemma\nobreakspace 24.2.11\null \nobreakspace\textup{{\textup  {(iv)}}\null }}.
Hence $\varphi'$ is an alternating chart, so $\iota_!Z\in\Past_{\mathrm{alt}}^+(\R^{n'}\times B)$.

For every $F\in Z$, intersecting $(\pi_\iota\times\id_B)^{-1}(F)$ with $\{\pi_\kappa x=0\}$ and projecting by $\pi_\iota\times\id_B$ recovers $F$, so $\iota_!$ is injective.
Because $\pi_\iota$ has connected fibres, $\iota_!Z=(\pi_\iota\times\id_B)^*Z$, so $\iota_!$ commutes strictly with base change (\lk{section*.1384}{Lemma\nobreakspace 13.3.3\null \nobreakspace\textup{{\textup  {(iv)}}\null }}).
Finally, $\pi_{\iota'\circ\iota}=\pi_\iota\circ\pi_{\iota'}$ gives $(\iota'\circ\iota)_!=\iota'_!\circ\iota_!$, yielding the functor to bisimplicial sets.

\emph{Assertions~\lk{section*.2778}{\textup{{\textup  {(ii)}}\null }} and~\lk{section*.2779}{\textup{{\textup  {(iii)}}\null }}.}
For $(z^2,z^1)\in\R^{b'}\times\R^{a'}$, $\pi_{\kappa\oplus\iota}(z^2,z^1)=(\pi_\kappa z^2,\pi_\iota z^1)$ is a linear surjection with connected fibres, so both $(\iota_!Z_1)\otimes(\kappa_!Z_2)=(\kappa_!Z_2)\times_B(\iota_!Z_1)$ and $(\kappa\oplus\iota)_!(Z_1\otimes Z_2)$ partition $\R^{b'+a'}\times B$ into the connected components, over $F_1\in Z_1$ and $F_2\in Z_2$, of $\{(z^2,z^1,\beta):(\pi_\kappa z^2,\beta)\in F_2,\ (\pi_\iota z^1,\beta)\in F_1\}$.
For~\lk{section*.2779}{\textup{{\textup  {(iii)}}\null }}, writing $\GlobeR{0}{1}$ for $\GlobeR{0}{1}\times B=(\delta^0_1)_!(\GlobeR{0}{0}\times B)$, applying~\lk{section*.2778}{\textup{{\textup  {(ii)}}\null }} to $\id_{\underline{n}}\oplus\delta^0_1=\delta^n_{n+1}$ and $\delta^0_1\oplus\id_{\underline{n}}=\delta^n_1$ yields $\GlobeR{0}{1}\otimes Z=(\delta^n_{n+1})_!Z=Z\times\R$ and $Z\otimes\GlobeR{0}{1}=(\delta^n_1)_!Z=\R\times Z$.
\end{proof}

\begin{proposition}[Median families join adjacent insertions]
\label{prop:ggray-median-homotopy}
Let $n\geq1$, $1\leq j\leq n$, $k\geq0$, let $P$ be a parameter polytope, put $B=\DSt{k}\times P$, and let $Z\in\Past_{\mathrm{alt}}^+(\R^n\times B)$ (\lk{construction.24.3.4}{Construction\nobreakspace 24.3.4\null }).
\begin{enumerate}[label=\textup{(\roman*)}]
  \item\ilb{item:ggray-median-homotopy-interpolation}
    We have $\mathfrak M_j(Z)\in\Past_{\mathrm{alt}}^+(\R^{n+1}\times\DSt{k}\times(P\times[0,1]))$; it restricts to $(\delta^n_{j+1})_!Z$ at $\tau=0$ and $(\delta^n_j)_!Z$ at $\tau=1$, and commutes strictly with base change.
  \item\ilb{item:ggray-median-homotopy-naturality}
    For every $\iota\colon\underline{n}\to\underline{n'}$ in $\Delta_{+,\inj}$ with $\iota(j)=j'$ and $\iota^+\colon\underline{n+1}\to\underline{n'+1}$ as in \lk{section*.2770}{Notation\nobreakspace 24.3.2\null \nobreakspace\textup{{\textup  {(3)}}\null }}, $\mathfrak M_{j'}(\iota_!Z)=\iota^+_!\mathfrak M_j(Z)$.
  \item\ilb{item:ggray-median-homotopy-stationarity}
    If $Z=(\delta^{n-1}_j)_!Z'$ for $Z'\in\Past_{\mathrm{alt}}^+(\R^{n-1}\times B)$, then $\mathfrak M_j(Z)=(\delta^n_j\circ\delta^{n-1}_j)_!Z'\times[0,1]$ is constant in $\tau$.
\end{enumerate}
\end{proposition}
\begin{proof}[prf:ggray-median-homotopy]
\emph{Assertion~\lk{section*.2781}{\textup{{\textup  {(i)}}\null }}.}
Define $\Psi\colon\R^{n+1}\times B\times[0,1]\to\R^n\times B\times[0,1]\times\R$ by
\[
  \Psi(u,\beta,\tau)=\bigl(\Med_{j,\tau}(u),\,\beta,\,\tau,\,u_{j+1}-u_j\bigr).
\]
By \lk{section*.2775}{Lemma\nobreakspace 24.3.5\null \nobreakspace\textup{{\textup  {(iii)}}\null }}, $\Psi$ is a bijection with explicit two-sided inverse $\Psi^{-1}(v,\beta,\tau,d)=(u,\beta,\tau)$ given by $u_r=v_r$ for $r<j$, $u_r=v_{r-1}$ for $r>j+1$, and
\[
  u_j=v_j-\clamp_{\varrho(\tau)}(d),
  \qquad
  u_{j+1}=v_j+d-\clamp_{\varrho(\tau)}(d).
\]
Because $\varrho\colon[0,1)\to[0,\infty)$ is PL (\lk{convention.24.1.1}{Convention\nobreakspace 24.1.1\null }) and $\operatorname{med}_\rho(s,t)=s+\clamp_\rho(t-s)$ is PL on $\R^2\times[0,\infty)$ (\lk{section*.2773}{Lemma\nobreakspace 24.3.5\null \nobreakspace\textup{{\textup  {(i)}}\null }}), both $\Psi$ and $\Psi^{-1}$ are PL over $\{\tau<1\}$ (\lk{lemma.11.1.13}{Lemma\nobreakspace 11.1.13\null }, \lk{proposition.A.11.13}{Proposition\nobreakspace A.11.13\null }).
For $D>0$, choose $\tau_0\in(0,1)$ with $\varrho(\tau_0)\geq D$.
On the open sets $\{\abs{u_{j+1}-u_j}<D,\ \tau>\tau_0\}$ and $\{\abs{d}<D,\ \tau>\tau_0\}$ we have $\clamp_{\varrho(\tau)}(d)=d$ for $d=u_{j+1}-u_j$.
There $\Psi(u,\beta,\tau)=(\pi_{\delta^n_j}u,\beta,\tau,u_{j+1}-u_j)$, and $\Psi^{-1}$ replaces $v_j$ by the pair $(v_j-d,v_j)$ and leaves $\beta$, $\tau$, and the other coordinates unchanged, so both maps are PL.
These open sets, for all $D>0$, and $\{\tau<1\}$ cover the source and the target, so $\Psi$ is a PL homeomorphism over $B\times[0,1]$ (\lk{section*.1265}{Lemma\nobreakspace 11.1.38\null \nobreakspace\textup{{\textup  {(i)}}\null }}).
The pieces $F\times[0,1]\times\R$ ($F\in Z$) are connected, so $\mathfrak M_j(Z)=\Psi^*(Z\times[0,1]\times\R)$.

Hence $\mathfrak M_j(Z)$ is a substratification of $\R^{n+1}\times\DSt{k}\times(P\times[0,1])$ refining the rows $S\times[0,1]$ (\lk{proposition.11.4.3}{Proposition\nobreakspace 11.4.3\null }, \lk{section*.1383}{Lemma\nobreakspace 13.3.3\null \nobreakspace\textup{{\textup  {(iii)}}\null }}) and has normalized rowwise products over $B\times[0,1]$ (\lk{lemma.24.1.21}{Lemma\nobreakspace 24.1.21\null }\lk{section*.2703}{\textup{{\textup  {(ii)}}\null }}, \lk{section*.2705}{\textup{{\textup  {(iv)}}\null }}).
Let $e\in\R^{n+1}\times S\times[0,1]$ for a row $S$ of $B$, and write $\Psi(e)=(v,\beta_0,\tau_0,d_0)$.
Let $\varphi\colon V\times\Cone(L)\xrightarrow{\cong}Z_S|_O$ ($V\subseteq\R^i\times S$, codimension $q=n-i$) be an alternating chart of $Z$ at $(v,\beta_0)$.
Crossing $\varphi$ with $\id_{[0,1]}\times\id_\R$ and pulling back along $\Psi$ yields a chart of $\mathfrak M_j(Z)_{S\times[0,1]}$ at $e$ of spatial dimension $i+1$ (codimension $(n+1)-(i+1)=q$).
Its leaf over $(\beta,\tau)$ is $\Med_{j,\tau}^{-1}(\ell)$ for a $q$-alternating leaf $\ell$ of $\varphi$ over $\beta$.
For every nonzero chord $u=y-y'\in\R^{n+1}$ of $\Med_{j,\tau}^{-1}(\ell)$, put $\bar u=\Med_{j,\tau}(y)-\Med_{j,\tau}(y')$; by \lk{section*.2774}{Lemma\nobreakspace 24.3.5\null \nobreakspace\textup{{\textup  {(ii)}}\null }} and \lk{section*.2727}{Lemma\nobreakspace 24.2.11\null \nobreakspace\textup{{\textup  {(v)}}\null }}, $\overline{\operatorname{var}}(u)\geq\overline{\operatorname{var}}(\bar u)\geq q$ if $\bar u\neq0$ and $\overline{\operatorname{var}}(u)\geq n\geq q$ if $\bar u=0$.
Thus $\mathfrak M_j(Z)$ is an alternating family.

For fixed $(\beta,\tau)\in B\times[0,1]$, choose a finite partition $C_1,\ldots,C_t$ of $\R^n$ into relatively open convex polyhedra refining $Z_\beta$ (\lk{definition.24.1.2}{Definition\nobreakspace 24.1.2\null }).
For $0<\tau<1$, $\Med_{j,\tau}$ is affine on each of the five relatively open convex regions cut out in $\R^{n+1}$ by the two hyperplanes $\{u_{j+1}-u_j=\pm\varrho(\tau)\}$.
The maps $\Med_{j,0}=\pi_{\delta^n_{j+1}}$ and $\Med_{j,1}=\pi_{\delta^n_j}$ are linear, and for $\tau\in\{0,1\}$ we take $\R^{n+1}$ as the only region.
Intersecting the preimages $\Med_{j,\tau}^{-1}(C_r)$ with these regions yields a finite partition of $\R^{n+1}$ into relatively open convex polyhedra refining $(\mathfrak M_j(Z))_{(\beta,\tau)}$.
Hence $\mathfrak M_j(Z)\in\Past_{\mathrm{alt}}^+(\R^{n+1}\times\DSt{k}\times(P\times[0,1]))$.

In the coordinates of $\Psi$, the slice at time $\tau$ of the piece with index $F\in Z$ is the connected set $F\times\{\tau\}\times\R$.
Hence the restrictions of $\mathfrak M_j(Z)$ to $\tau=0$ and $\tau=1$ are $(\delta^n_{j+1})_!Z$ and $(\delta^n_j)_!Z$ (\lk{construction.24.3.3}{Construction\nobreakspace 24.3.3\null }).
Let $g\colon B'\to B$ be a row-preserving PL map, and let $S'$ be a row of $B'$.
In the coordinates of $\Psi$, the pieces of both $(g\times\id_{[0,1]})^*\mathfrak M_j(Z)$ and $\mathfrak M_j(g^*Z)$ over $S'\times[0,1]$ are the sets $C\times[0,1]\times\R$, where $C$ runs over the connected components of $(\id_{\R^n}\times g|_{S'})^{-1}(F)$ for $F\in Z$.
Hence the two families are equal (\lk{definition.13.3.2}{Definition\nobreakspace 13.3.2\null }).

\emph{Assertion~\lk{section*.2782}{\textup{{\textup  {(ii)}}\null }}.}
Let $u\in\R^{n'+1}$.
By \lk{section*.2770}{Notation\nobreakspace 24.3.2\null \nobreakspace\textup{{\textup  {(3)}}\null }}, the $r$-th coordinate of both $\pi_\iota\Med_{j',\tau}(u)$ and $\Med_{j,\tau}(\pi_{\iota^+}u)$ is $u_{\iota(r)}$ for $r<j$, $\operatorname{med}_{\varrho(\tau)}(u_{j'},u_{j'+1})$ for $r=j$, and $u_{\iota(r)+1}$ for $r>j$.
Hence $\pi_\iota\circ\Med_{j',\tau}=\Med_{j,\tau}\circ\pi_{\iota^+}$, and $\mathfrak M_{j'}(\iota_!Z)=\iota^+_!\mathfrak M_j(Z)$.

\emph{Assertion~\lk{section*.2783}{\textup{{\textup  {(iii)}}\null }}.}
The projection $\pi_{\delta^{n-1}_j}$ deletes the $j$-th coordinate, which is the median, so
\[
  \pi_{\delta^{n-1}_j}\Med_{j,\tau}(u)=(u_1,\ldots,u_{j-1},u_{j+2},\ldots,u_{n+1})=\pi_{\delta^n_j\circ\delta^{n-1}_j}u
  \qquad(u\in\R^{n+1})
\]
for every $\tau\in[0,1]$ (\lk{section*.2769}{Notation\nobreakspace 24.3.2\null \nobreakspace\textup{{\textup  {(2)}}\null }}).
Taking preimages of the pieces of $Z'$ gives $\mathfrak M_j(Z)=(\delta^n_j\circ\delta^{n-1}_j)_!Z'\times[0,1]$.
\end{proof}

\begin{theorem}[Pascal coordinates stabilize strictly]
\label{thm:ggray-pascal-gauged-product}
Let $0\leq n\leq m$, let $k\geq0$, let $P$ be a parameter polytope, and put $B=\DSt{k}\times P$.
\begin{enumerate}[label=\textup{(\roman*)}]
  \item\ilb{item:ggray-pascal-gauged-product-stabilization}
    For every partition $Z$ of $\R^n\times B$,
    \[
      \Pasc_m^{-1}(Z\times\R^{m-n})=\Pasc_n^{-1}Z\times\R^{m-n}
    \]
    as partitions of $\R^m\times B$ (\lk{notation.24.2.8}{Notation\nobreakspace 24.2.8\null }, \lk{definition.24.2.19}{Definition\nobreakspace 24.2.19\null }, \lk{construction.24.3.3}{Construction\nobreakspace 24.3.3\null }).
    In particular, $\Pasc_{n+1}^{-1}(Z\times\R)=\Pasc_n^{-1}Z\times\R$.
  \item\ilb{item:ggray-pascal-gauged-product-bisimplicial}
    The assignment $Z\mapsto Z\times\R^{m-n}$ defines a map of bisimplicial sets from $\Past_{\mathrm{alt}}^+(\R^n\times\DSt{\bullet}\times\Delta^\bullet)$ to $\Past_{\mathrm{alt}}^+(\R^m\times\DSt{\bullet}\times\Delta^\bullet)$, and the diagram of bisimplicial sets
    \[
      \dg{201}{286.95752pt}{34.40326pt}{34.67136pt}
    \]
    commutes strictly (\lk{section*.2734}{Theorem\nobreakspace 24.2.16\null \nobreakspace\textup{{\textup  {(ii)}}\null }}, \lk{lemma.24.2.24}{Lemma\nobreakspace 24.2.24\null }, \lk{lemma.24.3.1}{Lemma\nobreakspace 24.3.1\null }).
\end{enumerate}
\end{theorem}
\begin{proof}[prf:ggray-pascal-gauged-product]
\emph{Assertion~\lk{section*.2785}{\textup{{\textup  {(i)}}\null }}.}
By \lk{section*.2740}{Lemma\nobreakspace 24.2.21\null \nobreakspace\textup{{\textup  {(ii)}}\null }} and induction on $m-n$, the first $n$ rows of $\Pasc_m$ form $(\Pasc_n\mid 0)$, that is, $(\Pasc_m x)_{\leq n}=\Pasc_n x_{\leq n}$ for every $x\in\R^m$ (\lk{convention.24.1.1}{Convention\nobreakspace 24.1.1\null }).
Let $F\in Z$; the corresponding piece of $Z\times\R^{m-n}$ is $F\times_B\R^{m-n}$ (\lk{construction.24.3.3}{Construction\nobreakspace 24.3.3\null }).
For every $(x,b)\in\R^m\times B$,
\[
  (\Pasc_m x,b)\in F\times_B\R^{m-n}
  \iff(\Pasc_n x_{\leq n},b)\in F
  \iff(x,b)\in\Pasc_n^{-1}F\times_B\R^{m-n},
\]
where $\Pasc_n^{-1}F=(\Pasc_n\times\id_B)^{-1}(F)$.
Thus $(\Pasc_m\times\id_B)^{-1}(F\times_B\R^{m-n})=\Pasc_n^{-1}F\times_B\R^{m-n}$ for every $F\in Z$.
By \lk{notation.24.2.8}{Notation\nobreakspace 24.2.8\null }, these sets are the pieces of $\Pasc_m^{-1}(Z\times\R^{m-n})$ and of $\Pasc_n^{-1}Z\times\R^{m-n}$, respectively.

\emph{Assertion~\lk{section*.2786}{\textup{{\textup  {(ii)}}\null }}.}
Because $(\sigma_{nm})_!Z=Z\times\R^{m-n}$, \lk{section*.2777}{Proposition\nobreakspace 24.3.6\null \nobreakspace\textup{{\textup  {(i)}}\null }} gives the left vertical map of bisimplicial sets, iterating \lk{lemma.24.3.1}{Lemma\nobreakspace 24.3.1\null } gives the right vertical map, and \lk{section*.2739}{Lemma\nobreakspace 24.2.21\null \nobreakspace\textup{{\textup  {(i)}}\null }}, \lk{section*.2734}{Theorem\nobreakspace 24.2.16\null \nobreakspace\textup{{\textup  {(ii)}}\null }}, and \lk{lemma.24.2.24}{Lemma\nobreakspace 24.2.24\null } give the horizontal maps.
Strict commutation follows from~\lk{section*.2785}{\textup{{\textup  {(i)}}\null }}.
\end{proof}

To assemble the ordered insertions of \lk{proposition.24.3.6}{Proposition\nobreakspace 24.3.6\null } into the stable monoid $\Past_{\mathrm{alt}}^+(\R^\omega)$, \lk{lemma.24.3.11}{Lemma\nobreakspace 24.3.11\null } compares the homotopy colimit over $\Delta_{+,\inj}$ with the sequential colimit along last-position insertions.

\begin{notation}[Telescopes on ordered injections]
\label{not:ggray-telescope}
Let $s=(-)\oplus\underline{1}$ on $\Delta_{+,\inj}$ (\lk{notation.24.3.2}{Notation\nobreakspace 24.3.2\null }), and let $X\colon\Delta_{+,\inj}\to\sSet$ be a functor.
Write $X^{\mathrm{tel}}=\colim_m X\circ s^m$, the colimit along the maps $X(\delta^{\abs{I}+m}_{\abs{I}+m+1})\colon X(I\oplus\underline{m})\to X(I\oplus\underline{m+1})$, and $\operatorname{Tel}X=X^{\mathrm{tel}}(\underline{0})=\colim_m X(\underline{m})$.
\end{notation}

\begin{lemma}[Shift-invariant homotopy colimits]
\label{lem:ggray-shift-invariance}
Let $s=(-)\oplus\underline{1}$ on $\Delta_{+,\inj}$, let $\eta_I=\delta^{\abs{I}}_{\abs{I}+1}\colon I\to sI$ ($I\in\Delta_{+,\inj}$, \lk{notation.24.3.2}{Notation\nobreakspace 24.3.2\null }), let $Y\colon\Delta_{+,\inj}\to\sSet$ be a functor, and let $a\colon Y\Rightarrow Ys$ be a natural transformation inducing $E^a\colon\operatorname{hocolim}_{\Delta_{+,\inj}}Y\to\operatorname{hocolim}_{\Delta_{+,\inj}}(Ys)$ (\lk{proposition.A.9.3}{Proposition\nobreakspace A.9.3\null }).
\begin{enumerate}[label=\textup{(\roman*)}]
  \item\ilb{item:ggray-shift-invariance-equivalence}
    If there exist finite chains of simplicial homotopies, natural in $I\in\Delta_{+,\inj}$, connecting $a_I$ to $Y(\eta_I)$ and $a_{sI}$ to $Y(s\eta_I)$, then $\abs{E^a}$ is a homotopy equivalence (in particular, $E^a$ is a weak equivalence).
  \item\ilb{item:ggray-shift-invariance-mono}
    If every component $a_I\colon Y(I)\to Y(sI)$ is a monomorphism of simplicial sets, then $E^a$ is a monomorphism of simplicial sets.
\end{enumerate}
\end{lemma}
\begin{proof}[prf:ggray-shift-invariance]
\emph{Assertion~\lk{section*.2788}{\textup{{\textup  {(i)}}\null }}.}
Let $\operatorname{sh}\colon\operatorname{hocolim}_{\Delta_{+,\inj}}(Ys)\to\operatorname{hocolim}_{\Delta_{+,\inj}}Y$ be the simplicial map induced by the endofunctor $s$, sending $(I_0\to\cdots\to I_p,\,z\in Y(sI_0)_p)$ to $(sI_0\to\cdots\to sI_p,\,z)$ (\lk{proposition.A.9.3}{Proposition\nobreakspace A.9.3\null }).
On categories of elements, $\operatorname{sh}\circ E^a$ sends $(I,y)\mapsto(sI,a_I(y))$, and $E^a\circ\operatorname{sh}$ sends $(I,z)\mapsto(sI,a_{sI}(z))$.
For every functor $Z\colon\Delta_{+,\inj}\to\sSet$, the diagonal formula of \lk{proposition.A.9.3}{Proposition\nobreakspace A.9.3\null } identifies a $p$-simplex of $\operatorname{hocolim}_{\Delta_{+,\inj}}(Z\times\Delta^1)$ with a triple $(I_0\to\cdots\to I_p,\,z\in Z(I_0)_p,\,\theta\in\Delta^1_p)$, giving a canonical isomorphism
\[
  \operatorname{hocolim}_{\Delta_{+,\inj}}(Z\times\Delta^1)
  \cong\bigl(\operatorname{hocolim}_{\Delta_{+,\inj}}Z\bigr)\times\Delta^1.
\]
Hence every natural simplicial homotopy $H\colon Z\times\Delta^1\Rightarrow Z'$ induces a simplicial homotopy on homotopy colimits, and therefore a homotopy after geometric realization (\lk{proposition.A.9.8}{Proposition\nobreakspace A.9.8\null }).
Using the assumed natural chains of homotopies connecting $a_I$ to $Y(\eta_I)$ and $a_{sI}$ to $Y(s\eta_I)$, the maps $\abs{\operatorname{sh}\circ E^a}$ and $\abs{E^a\circ\operatorname{sh}}$ are homotopic to the maps induced by $(I,y)\mapsto(sI,Y(\eta_I)(y))$ and $(I,z)\mapsto(sI,Y(s\eta_I)(z))$, respectively.
Meanwhile, the natural morphisms $\eta_I\colon I\to sI$ supply natural transformations $\id_{\int Y_p}\Rightarrow[(I,y)\mapsto(sI,Y(\eta_I)(y))]$ and $\id_{\int(Ys)_p}\Rightarrow[(I,z)\mapsto(sI,Y(s\eta_I)(z))]$ compatible with simplicial operators in $p$, so both target endofunctors induce maps homotopic to the identity after realization (\lk{proposition.A.9.3}{Proposition\nobreakspace A.9.3\null }).
Thus $\abs{\operatorname{sh}}$ is a two-sided homotopy inverse to $\abs{E^a}$.

\emph{Assertion~\lk{section*.2789}{\textup{{\textup  {(ii)}}\null }}.}
On $p$-simplices of the diagonal (\lk{proposition.A.9.3}{Proposition\nobreakspace A.9.3\null }), $E^a$ sends $(I_0\to\cdots\to I_p,\,y)$ to $(I_0\to\cdots\to I_p,\,a_{I_0}(y))$, which is injective whenever every $a_{I_0}$ is injective.
\end{proof}

\begin{lemma}[Semistable diagrams on ordered injections]
\label{lem:ggray-semistable}
Let $X\colon\Delta_{+,\inj}\to\sSet$ be a functor such that every last-position insertion $X(\delta^n_{n+1})\colon X(\underline{n})\to X(\underline{n+1})$ ($n\geq0$, \lk{notation.24.3.2}{Notation\nobreakspace 24.3.2\null }) is a monomorphism of simplicial sets.
Suppose given, for all $n\geq1$ and $1\leq j\leq n$, simplicial homotopies $H^n_j\colon X(\underline{n})\times\Delta^1\to X(\underline{n+1})$ from $X(\delta^n_{j+1})$ to $X(\delta^n_j)$ such that:
\begin{enumerate}[label=\textup{(\roman*)}]
  \item\ilb{item:ggray-semistable-naturality-semistability-homotopies} $X(\iota^+)\circ H^n_j=H^{n'}_{j'}\circ(X(\iota)\times\id_{\Delta^1})$ for every $\iota\colon\underline{n}\to\underline{n'}$ with $\iota(j)=j'$ and $\iota^+$ as in \lk{section*.2770}{Notation\nobreakspace 24.3.2\null \nobreakspace\textup{{\textup  {(3)}}\null }};
  \item\ilb{item:ggray-semistable-stationarity-degeneracies} $H^n_j\circ(X(\delta^{n-1}_j)\times\id_{\Delta^1})$ is the constant homotopy.
\end{enumerate}
Then the maps (\lk{notation.24.3.9}{Notation\nobreakspace 24.3.9\null })
\[
  \operatorname{hocolim}_{\Delta_{+,\inj}}X
  \longrightarrow\operatorname{hocolim}_{\Delta_{+,\inj}}X^{\mathrm{tel}}
  \longleftarrow\operatorname{Tel}X
\]
are weak equivalences, and for every $n\geq0$ the two resulting maps from $X(\underline{n})$ to $\operatorname{hocolim}_{\Delta_{+,\inj}}X^{\mathrm{tel}}$ are homotopic after geometric realization.
\end{lemma}
\begin{proof}[prf:ggray-semistable]
Write $\eta_I=\delta^{\abs{I}}_{\abs{I}+1}\colon I\to sI$ ($I\in\Delta_{+,\inj}$).
By~\lk{section*.2791}{\textup{{\textup  {(i)}}\null }}, concatenating the homotopies $H^{\abs{I}+m}_{\abs{I}+r}$ produces, for all $m\geq0$ and $1\leq j<j'\leq m+1$, a finite chain of simplicial homotopies between $X(\id_I\oplus\delta^m_j)$ and $X(\id_I\oplus\delta^m_{j'})$ that is strictly natural in $I\in\Delta_{+,\inj}$.

\emph{Step~1: $\operatorname{hocolim}_{\Delta_{+,\inj}}X\xrightarrow{\simeq}\operatorname{hocolim}_{\Delta_{+,\inj}}X^{\mathrm{tel}}$.}
Fix $m\geq0$, set $Y=X\circ s^m$, and put $a_I=X(\id_I\oplus\delta^m_{m+1})\colon Y(I)\to Y(sI)$, a monomorphism by hypothesis.
Then $Y(\eta_I)=X(\id_I\oplus\delta^m_1)$, $a_{sI}=X(\id_I\oplus\delta^{m+1}_{m+2})$, and $Y(s\eta_I)=X(\id_I\oplus\delta^{m+1}_1)$, which are connected to $a_I$ and $a_{sI}$ respectively by natural finite chains of simplicial homotopies.
By \lk{lemma.24.3.10}{Lemma\nobreakspace 24.3.10\null }, every transition map $\operatorname{hocolim}_{\Delta_{+,\inj}}(Xs^m)\to\operatorname{hocolim}_{\Delta_{+,\inj}}(Xs^{m+1})$ is a monomorphism and a weak equivalence.
Since $\operatorname{hocolim}_{\Delta_{+,\inj}}$ preserves colimits (\lk{proposition.A.9.3}{Proposition\nobreakspace A.9.3\null }), \lk{proposition.A.9.2}{Proposition\nobreakspace A.9.2\null } shows that $\operatorname{hocolim}_{\Delta_{+,\inj}}X\to\colim_m\operatorname{hocolim}_{\Delta_{+,\inj}}(Xs^m)\cong\operatorname{hocolim}_{\Delta_{+,\inj}}X^{\mathrm{tel}}$ is a weak equivalence.

\emph{Step~2: $X^{\mathrm{tel}}$ sends every morphism to a weak equivalence.}
Every morphism of $\Delta_{+,\inj}$ factors into insertions $\delta^n_j$.
For one such insertion, put $Y_m=X(\underline{n+m})$ and let $\operatorname{st}_m\colon Y_m\to Y_{m+1}$ be the last-position insertion.
Under the canonical identification of the colimits of $(Y_m)_m$ and $(Y_{m+1})_m$, the induced map $f_\infty=X^{\mathrm{tel}}(\delta^n_j)$ is the colimit of $f_m=X(\delta^{n+m}_j)\colon Y_m\to Y_{m+1}$.
Write $Y_\infty=\colim_mY_m$ and let $i_m\colon Y_m\to Y_\infty$ be the structure maps.

The successive median homotopies from $\operatorname{st}_m$ to $f_m$ are $H_r^{n+m}$ for $r=n+m,n+m-1,\ldots,j$.
Naturality (\lk{section*.2791}{\textup{{\textup  {(i)}}\null }}) for the last-position insertion identifies the restrictions of the corresponding homotopies at stage $m+1$ with their composites with $\operatorname{st}_{m+1}$ at stage $m$.
The additional first homotopy $H^{n+m+1}_{n+m+1}$ at stage $m+1$ is constant on the image of $\operatorname{st}_m$ by~\lk{section*.2792}{\textup{{\textup  {(ii)}}\null }}.

Realize the stage-zero chain in $\abs{Y_\infty}$ on $[1/2,1]$ and extend it constantly on $[0,1/2]$.
At stage $m+1$, use the interval $[2^{-(m+2)},2^{-(m+1)}]$ for the first homotopy, retain the previous time intervals for the other homotopies, and extend constantly before the first and after the last allotted interval.
An empty chain gives a constant homotopy.
The resulting maps $\abs{Y_m}\times[0,1]\to\abs{Y_\infty}$ agree on the inclusions $\abs{\operatorname{st}_m}$ by the two compatibility properties.
Their initial and final maps are $\abs{i_m}$ and $\abs{i_{m+1}f_m}$.
Geometric realization preserves colimits and finite products (\lk{proposition.A.9.8}{Proposition\nobreakspace A.9.8\null }), and $-\times\Delta^1$ preserves colimits of simplicial sets, so
\[
  \colim_m\bigl(\abs{Y_m}\times[0,1]\bigr)
  \cong\abs[\big]{\colim_m(Y_m\times\Delta^1)}
  \cong\abs{Y_\infty}\times[0,1].
\]
Thus these maps induce a homotopy from $\id_{\abs{Y_\infty}}$ to $\abs{f_\infty}$, which proves the claim.

\emph{Step~3: $\operatorname{Tel}X\xrightarrow{\simeq}\operatorname{hocolim}_{\Delta_{+,\inj}}X^{\mathrm{tel}}$ and level compatibility.}
Since $\underline{0}$ is initial in $\Delta_{+,\inj}$, $N(\Delta_{+,\inj})$ is contractible; by Step~2 and \lk{proposition.A.9.4}{Proposition\nobreakspace A.9.4\null }, $\operatorname{Tel}X=X^{\mathrm{tel}}(\underline{0})\to\operatorname{hocolim}_{\Delta_{+,\inj}}X^{\mathrm{tel}}$ and every $X^{\mathrm{tel}}(\underline{n})\to\operatorname{hocolim}_{\Delta_{+,\inj}}X^{\mathrm{tel}}$ are weak equivalences.
The unique morphism $u_n\colon\underline{0}\to\underline{n}$ gives a simplicial homotopy in $\operatorname{hocolim}_{\Delta_{+,\inj}}X^{\mathrm{tel}}$ comparing the inclusion from $\operatorname{Tel}X$ with $X^{\mathrm{tel}}(u_n)$ followed by the inclusion from $X^{\mathrm{tel}}(\underline{n})$.
The two resulting maps $X(\underline{n})\to X^{\mathrm{tel}}(\underline{n})=\colim_m X(\underline{n+m})$ are represented in $X(\underline{n+m})$ with $m=n$ by $X(\id_{\underline{n}}\oplus u_n)$ and $X(u_n\oplus\id_{\underline{n}})\colon X(\underline{n})\to X(\underline{2n})$.
These insert $n$ free elements after and before $\underline{n}$, respectively.
Moving one inserted element at a time from the last to the first position gives a finite chain of simplicial homotopies between them, composed of the homotopies $H$, and hence a homotopy after realization.
\end{proof}

\begin{construction}[The stable alternating monoid]
\label{con:ggray-stable-monoid}
For $k\geq0$, let
\[
  \mathcal M^+(k)=\operatorname{hocolim}_{\underline{n}\in\Delta_{+,\inj}}\Past_{\mathrm{alt}}^+(\R^n\times\DSt{k}\times\Delta^\bullet)
\]
be the Bousfield--Kan model (\lk{proposition.A.9.3}{Proposition\nobreakspace A.9.3\null }) of the functor of \lk{section*.2777}{Proposition\nobreakspace 24.3.6\null \nobreakspace\textup{{\textup  {(i)}}\null }}, and put $\Past_{\mathrm{alt}}^+(\R^\omega)_k=\abs{\mathcal M^+(k)}$.
Its multiplication is
\[
  \bigl((I_0\to\cdots\to I_p,\,Z),\,(I'_0\to\cdots\to I'_p,\,Z')\bigr)
  \longmapsto\bigl(I'_0\oplus I_0\to\cdots\to I'_p\oplus I_p,\,Z\otimes Z'\bigr),
\]
with unit $(\underline{0}=\cdots=\underline{0},\,\GlobeR{0}{0}\times\DSt{k}\times\Delta^p)$.
\end{construction}

\begin{proposition}[The stable alternating monoid is strict]
\label{prop:ggray-stable-monoid-strict}
Let $\mathcal M^+$ and $\Past_{\mathrm{alt}}^+(\R^\omega)$ be as in \lk{construction.24.3.12}{Construction\nobreakspace 24.3.12\null }.
Then $\mathcal M^+$ is a simplicial object in strict simplicial monoids, and $\Past_{\mathrm{alt}}^+(\R^\omega)$ is a strict monoid in simplicial spaces.
The inclusions at constant chains assemble into a monoid homomorphism $\coprod_{n\geq0}\Past_{\mathrm{alt}}^+(\R^n)\to\Past_{\mathrm{alt}}^+(\R^\omega)$.
\end{proposition}
\begin{proof}[prf:ggray-stable-monoid-strict]
The reversed ordinal sum $(I,I')\mapsto I'\oplus I$ on $\Delta_{+,\inj}$ is strictly associative with unit $\underline{0}$.
The product $\otimes$ on $\Past_{\mathrm{alt}}^+$ is strictly associative and unital (\lk{proposition.24.2.27}{Proposition\nobreakspace 24.2.27\null }), and $(\iota_!Z)\otimes(\kappa_!Z')=(\kappa\oplus\iota)_!(Z\otimes Z')$ (\lk{section*.2778}{Proposition\nobreakspace 24.3.6\null \nobreakspace\textup{{\textup  {(ii)}}\null }}).
Hence the multiplication of \lk{construction.24.3.12}{Construction\nobreakspace 24.3.12\null } is associative and unital on the bisimplicial replacement of \lk{proposition.A.9.3}{Proposition\nobreakspace A.9.3\null }, and therefore on its diagonal $\mathcal M^+(k)$, and it commutes strictly with the simplicial operators in $k$.
Realization preserves finite products (\lk{proposition.A.9.8}{Proposition\nobreakspace A.9.8\null }), so $\Past_{\mathrm{alt}}^+(\R^\omega)$ is a strict monoid in simplicial spaces, and the inclusions at constant chains assemble into a strict monoid homomorphism $\coprod_{n\geq0}\Past_{\mathrm{alt}}^+(\R^n)\to\Past_{\mathrm{alt}}^+(\R^\omega)$.
\end{proof}

\begin{theorem}[Stable alternating monoid and tame stabilization]
\label{thm:ggray-stable-escape}
Let $\Past_{\mathrm{alt}}^+(\R^\omega)$ be the stable alternating monoid of \lk{construction.24.3.12}{Construction\nobreakspace 24.3.12\null }.
For $k\geq0$ and $\underline{n}\in\Delta_{+,\inj}$, put
\[
  X_k(\underline{n})=\Past_{\mathrm{alt}}^+(\R^n\times\DSt{k}\times\Delta^\bullet),
  \qquad
  C_k=\abs[\big]{\operatorname{hocolim}_{\Delta_{+,\inj}}X_k^{\mathrm{tel}}}.
\]
There is a zigzag of levelwise weak homotopy equivalences of simplicial spaces, natural in $k\geq0$,
\[
  \Past_{\mathrm{alt}}^+(\R^\omega)
  \xrightarrow{\;\simeq\;}
  C_\bullet
  \xleftarrow{\;\simeq\;}
  \colim_n\Past_{\mathrm{alt}}^+(\R^n)
  \xrightarrow[\;\simeq\;]{\;\Pasc_\infty^{-1}\;}
  \colim_n\Past_{\mathrm{tame}}^+(\FlagR{n}).
\]
Here $(-)^{\mathrm{tel}}$ is as in \lk{notation.24.3.9}{Notation\nobreakspace 24.3.9\null }, the sequential colimits are taken along $Z\mapsto\GlobeR{0}{1}\otimes Z=Z\times\R$ and $X\mapsto X\times\R$ (\lk{lemma.24.3.1}{Lemma\nobreakspace 24.3.1\null }), and $\Pasc_\infty^{-1}=\colim_n\Pasc_n^{-1}$ is induced by the Pascal maps $\Pasc_n^{-1}\colon\Past_{\mathrm{alt}}^+(\R^n)\to\Past_{\mathrm{tame}}^+(\FlagR{n})$ (\lk{definition.24.2.19}{Definition\nobreakspace 24.2.19\null }, \lk{section*.2739}{Lemma\nobreakspace 24.2.21\null \nobreakspace\textup{{\textup  {(i)}}\null }}).
Under this zigzag, for every $n\geq0$, the inclusion at constant chains $\Past_{\mathrm{alt}}^+(\R^n)\to\Past_{\mathrm{alt}}^+(\R^\omega)$ (\lk{proposition.24.3.13}{Proposition\nobreakspace 24.3.13\null }) corresponds, up to homotopy natural in $k$, to the colimit inclusion into $\colim_m\Past_{\mathrm{alt}}^+(\R^m)$.
\end{theorem}
\begin{proof}[prf:ggray-stable-escape]
Fix $k\geq0$ and write $X=X_k$.
Every last-position insertion $X(\delta^n_{n+1})$ ($n\geq0$) is a monomorphism (\lk{section*.2777}{Proposition\nobreakspace 24.3.6\null \nobreakspace\textup{{\textup  {(i)}}\null }}).
For all $n\geq1$, $1\leq j\leq n$, $p\geq0$, every $Z\in X(\underline{n})_p$, and every $\alpha\colon[p]\to[1]$ with induced affine map $\alpha_*\colon\Delta^p\to[0,1]$, pulling back the median family $\mathfrak M_j(Z)$ of \lk{section*.2781}{Proposition\nobreakspace 24.3.7\null \nobreakspace\textup{{\textup  {(i)}}\null }} along $\id_{\DSt{k}}\times(\id_{\Delta^p},\alpha_*)$ defines a simplicial homotopy $H^n_j\colon X(\underline{n})\times\Delta^1\to X(\underline{n+1})$ from $X(\delta^n_{j+1})$ to $X(\delta^n_j)$, natural in $k$.
By \lk{proposition.24.3.7}{Proposition\nobreakspace 24.3.7\null }\lk{section*.2782}{\textup{{\textup  {(ii)}}\null }}--\lk{section*.2783}{\textup{{\textup  {(iii)}}\null }}, these homotopies satisfy hypotheses~\lk{section*.2791}{\textup{{\textup  {(i)}}\null }} and~\lk{section*.2792}{\textup{{\textup  {(ii)}}\null }} of \lk{lemma.24.3.11}{Lemma\nobreakspace 24.3.11\null }.
Because geometric realization preserves colimits (\lk{proposition.A.9.8}{Proposition\nobreakspace A.9.8\null }), we have $\abs{\operatorname{Tel}X}\cong\colim_n\Past_{\mathrm{alt}}^+(\R^n)_k$.
Applying \lk{lemma.24.3.11}{Lemma\nobreakspace 24.3.11\null } and realizing in the external simplex direction yields the first two weak homotopy equivalences of the zigzag and the level-compatibility homotopy; both are natural in $k$ because $\mathcal M^+(k)$ and $\mathfrak M_j$ commute with base change in $\DSt{k}$.

By \lk{section*.2786}{Theorem\nobreakspace 24.3.8\null \nobreakspace\textup{{\textup  {(ii)}}\null }}, the Pascal maps $\Pasc_n^{-1}$ assemble into a map of sequential diagrams of simplicial sets along the monomorphisms $Z\mapsto\GlobeR{0}{1}\otimes Z=Z\times\R$ (\lk{section*.2777}{Proposition\nobreakspace 24.3.6\null \nobreakspace\textup{{\textup  {(i)}}\null }}, \lk{section*.2779}{Proposition\nobreakspace 24.3.6\null \nobreakspace\textup{{\textup  {(iii)}}\null }}) and $X\mapsto X\times\R$ (\lk{lemma.24.3.1}{Lemma\nobreakspace 24.3.1\null }), commuting strictly with simplicial operators in $k$, and therefore induce $\Pasc_\infty^{-1}=\colim_n\Pasc_n^{-1}$.
For every $n,k\geq0$, $\Pasc_n^{-1}\colon\Past_{\mathrm{alt}}^+(\R^n)_k\to\Past_{\mathrm{tame}}^+(\FlagR{n})_k$ is a weak homotopy equivalence (\lk{section*.2739}{Lemma\nobreakspace 24.2.21\null \nobreakspace\textup{{\textup  {(i)}}\null }}, \lk{theorem.24.2.41}{Theorem\nobreakspace 24.2.41\null }).
By \lk{proposition.A.9.2}{Proposition\nobreakspace A.9.2\null }, \lk{proposition.A.9.8}{Proposition\nobreakspace A.9.8\null }, and \lk{proposition.A.9.9}{Proposition\nobreakspace A.9.9\null }, $\Pasc_\infty^{-1}$ is a weak homotopy equivalence in every degree $k\geq0$.
\end{proof}

\section{Tame escape equivalence}\label{sec:gnerve-tame-escape}

This section proves that the inclusion $\iota\colon\Past_{\mathrm{tame}}^+(\FlagR{n})\to\PastR[+]{n}$ is a levelwise weak homotopy equivalence (\lk{theorem.24.4.47}{Theorem\nobreakspace 24.4.47\null }).
Its main input is the shell zoom $\Zoom_{\mathrm{shell}}$ of \lk{construction.24.4.14}{Construction\nobreakspace 24.4.14\null }, a $\Lambda_{\mathcal Z}$-tame family whose slope bound $\Lambda_{\mathcal Z}$ does not depend on the number of shells (\lk{proposition.24.4.21}{Proposition\nobreakspace 24.4.21\null }).
The shell zoom replaces the coordinatewise dyadic zoom of \lk{construction.19.1.4}{Construction\nobreakspace 19.1.4\null }, which for $n\geq2$ takes a $1$-tame family to an escape family that is not tame (\lk{lemma.24.4.3}{Lemma\nobreakspace 24.4.3\null }).
We prove that $\iota$ is a weak equivalence by the following criterion.

\begin{lemma}[Free-lift weak equivalence criterion]
\label{lem:gnerve-free-lift}
Let $X\xrightarrow{f}Y\xrightarrow{g}Z$ be continuous maps of topological spaces such that $g\circ f$ is a weak homotopy equivalence.
Suppose that for every $m\geq0$ and every continuous map $\beta\colon S^m\to Y$, there exist a continuous map $\alpha\colon S^m\to X$ and a free homotopy $H\colon S^m\times[0,1]\to Y$ with $H(-,0)=\beta$ and $H(-,1)=f\circ\alpha$.
Then both $f$ and $g$ are weak homotopy equivalences.
\end{lemma}
\begin{proof}[prf:gnerve-free-lift]
If $X=\varnothing$, then the $m=0$ hypothesis forces $Y=\varnothing$, and since $g\circ f$ is a weak homotopy equivalence also $Z=\varnothing$, so $f$ and $g$ are homeomorphisms.
Assume $X\neq\varnothing$.

\emph{Step~1: $\pi_0(f)$ and $\pi_0(g)$ are bijective.}
For $m=0$, applying the hypothesis to constant maps $S^0\to\{y\}$ shows that $\pi_0(f)\colon\pi_0(X)\to\pi_0(Y)$ is surjective.
Since $\pi_0(g)\circ\pi_0(f)=\pi_0(g\circ f)$ is bijective, both $\pi_0(f)$ and $\pi_0(g)$ are bijective.

\emph{Step~2: for $m\geq1$ and every basepoint, $g_*$ is an isomorphism on $\pi_m$.}
Let $m\geq1$ and choose a basepoint $x_0\in X$, putting $y_0=f(x_0)$ and $z_0=g(y_0)$.
Since $(g\circ f)_*=g_*\circ f_*$ is an isomorphism, $g_*\colon\pi_m(Y,y_0)\to\pi_m(Z,z_0)$ is surjective.
Let $[\beta]\in\ker(g_*)$ be represented by $\beta\colon(S^m,s_0)\to(Y,y_0)$.
By hypothesis there exist $\alpha\colon S^m\to X$ and a free homotopy $H\colon S^m\times[0,1]\to Y$ from $\beta$ to $f\circ\alpha$.
Along the path $\gamma(t)=H(s_0,t)$ in $Y$ from $y_0$ to $f(\alpha(s_0))$, basepoint change (\lk{proposition.A.10.1}{Proposition\nobreakspace A.10.1\null }) gives $[\beta]=\gamma_\#(f_*([\alpha]))$ with $[\alpha]\in\pi_m(X,\alpha(s_0))$.
Since $[\beta]\in\ker(g_*)$, the neutral element $e$ of $\pi_m(Z,z_0)$ satisfies
\[
  e=g_*([\beta])=(g\circ\gamma)_\#\bigl((g\circ f)_*([\alpha])\bigr).
\]
Because both $(g\circ\gamma)_\#$ and $(g\circ f)_*\colon\pi_m(X,\alpha(s_0))\to\pi_m(Z,g(f(\alpha(s_0))))$ are isomorphisms, $[\alpha]$ is the neutral element of $\pi_m(X,\alpha(s_0))$, and hence $[\beta]=\gamma_\#(f_*([\alpha]))$ is the neutral element of $\pi_m(Y,y_0)$.
Thus $g_*\colon\pi_m(Y,y_0)\to\pi_m(Z,z_0)$ is an isomorphism.
Every path component of $Y$ meets $f(X)$ because $\pi_0(f)$ is surjective (Step~1), so $g_*$ is an isomorphism on $\pi_m$ for every basepoint of $Y$.
Hence $g$ is a weak homotopy equivalence, and so is $f$ by two-out-of-three.
\end{proof}

The following family shows that the coordinatewise dyadic zoom does not preserve tameness.

\begin{definition}[A graph and its dyadic zoom]
\label{def:gnerve-dyadic-graph}
Let $n\geq2$ and $0<a<b$, and for $u\in\R$ put
\[
  f_b(u)=\min\bigl\{b,\max\{0,u-2b\}\bigr\}.
\]
Let $w=t_1\in[0,1]$ be the coordinate of $\DSt{1}$, with rows $\{w=0\}$ and $\{w>0\}$ (\lk{definition.11.4.4}{Definition\nobreakspace 11.4.4\null }).
Let $E_b$ be the partition of $\R^n\times\DSt{1}$ into the products of the sets $\{z_1<f_b(z_2)\}$, $\{z_1=f_b(z_2)\}$, and $\{z_1>f_b(z_2)\}$ with the rows of $\DSt{1}$, and let $G_{a,b}$ be its component pullback along $(y,w)\mapsto(\psi_{a,b}^n(y,w),w)$ (\lk{construction.19.1.4}{Construction\nobreakspace 19.1.4\null }, \lk{definition.13.2.9}{Definition\nobreakspace 13.2.9\null }).
\end{definition}

\begin{lemma}[The dyadic zoom does not preserve tameness]
\label{lem:gnerve-dyadic-graph}
Let $n\geq2$ and $0<a<b$, and let $E_b$ and $G_{a,b}$ be as in \lk{definition.24.4.2}{Definition\nobreakspace 24.4.2\null }.
Then $E_b$ and $G_{a,b}$ are escape families over $\DSt{1}$ (\lk{definition.13.6.4}{Definition\nobreakspace 13.6.4\null }), $E_b$ is $1$-tame, and $G_{a,b}$ is not tame (\lk{definition.24.1.12}{Definition\nobreakspace 24.1.12\null }).
\end{lemma}
\begin{proof}[prf:gnerve-dyadic-graph]
\emph{Step~1: $E_b$ and $G_{a,b}$ are escape families.}
Write $\psi_w=\psi_{a,b}(-,w)$.
By \lk{section*.2296}{Lemma\nobreakspace 19.1.6\null \nobreakspace\textup{{\textup  {(i)}}\null }}, $\psi_w$ is an increasing homeomorphism from $\R$ onto $\R$ for $w>0$ and onto $(-b,b)$ for $w=0$.
Since $f_b(\psi_0(u))=0$ for every $u\in\R$, the function
\[
  g(u,w)=\psi_w^{-1}\bigl(f_b(\psi_w(u))\bigr)
\]
is defined on $\R\times[0,1]$, and it is PL by the same assertion.
The pieces of $G_{a,b}$ over each row are $\{y_1<g(y_2,w)\}$, $\{y_1=g(y_2,w)\}$, and $\{y_1>g(y_2,w)\}$.
For $F(u,w)=f_b(u)$ and for $F=g$, the map
\[
  (y,w)\longmapsto\bigl(y_1-F(y_2,w),\,y_2,\ldots,y_n,\,w\bigr)
\]
is a PL flag homeomorphism over $\DSt{1}$ (\lk{definition.13.2.3}{Definition\nobreakspace 13.2.3\null }).
It pulls the constant family with the pieces $\{y_1<0\}$, $\{y_1=0\}$, and $\{y_1>0\}$ over each row back to $E_b$ and to $G_{a,b}$, respectively.
The constant family is an escape family, so $E_b$ and $G_{a,b}$ are escape families (\lk{lemma.18.1.15}{Lemma\nobreakspace 18.1.15\null }).

\emph{Step~2: $E_b$ is $1$-tame.}
Let $S$ be a row of $\DSt{1}$.
At every point of the graph, the map
\[
  (\R^{n-1}\times S)\times\R\longrightarrow\R^n\times S,
  \qquad
  \bigl((z_2,\ldots,z_n,w),c\bigr)\longmapsto\bigl(c+f_b(z_2),z_2,\ldots,z_n,w\bigr),
\]
is a row chart of spatial dimension $n-1$, where $\R$ is the cone on two points (\lk{definition.13.2.16}{Definition\nobreakspace 13.2.16\null }).
Its slopes are at most $1$ because $f_b$ is $1$-Lipschitz.
At every other point, the identity of a connected open neighbourhood inside its piece is a row chart of spatial dimension $n$ and has slopes at most $0$.

\emph{Step~3: $G_{a,b}$ is not tame.}
Put $\delta=b-a$, let $d\geq0$ be an integer, and put $w=2^{-d-1}$ and $r=(1+\delta)(d+1)$.
By \lk{construction.19.1.2}{Construction\nobreakspace 19.1.2\null }, $\psi_w(y)$ is the median of $y-r$, $\operatorname{dy}_{a,b}(y)$, and $y+r$.
Let $a+d<u<a+d+1$, and put
\[
  h(u)=\operatorname{dy}_{a,b}(u)=b-\delta\,2^{-d}+\delta\,2^{-d-1}(u-a-d)\in(a,b),
  \qquad
  v(u)=r+2b+h(u).
\]
Then $u-r<a$ and $u+r>b$, so $\psi_w(u)=h(u)$.
Since $\operatorname{dy}_{a,b}(v(u))<b<v(u)-r$, we have $\psi_w(v(u))=2b+h(u)$ and $f_b(\psi_w(v(u)))=h(u)=\psi_w(u)$.
Hence the open segment
\[
  \bigl\{(u,v(u),0,\ldots,0):a+d<u<a+d+1\bigr\}
\]
lies in the graph $\{y_1=g(y_2,w)\}$.
A row chart at a point of this segment has spatial dimension $n-1$, and its leaf over $w$ through the cone point is the intersection of this graph with an open subset of $\R^n$.
If the chart has slopes at most $\Lambda$, then comparing two points of the segment in this leaf gives $\Lambda\geq2^{d+1}/\delta$.
Since $d$ is arbitrary, $G_{a,b}$ is not tame.
\end{proof}

\begin{notation}[Clamps and outward dilations]
\label{not:gnerve-boxes}
Let $n\geq0$ and $R>0$.
We use the sup norm, the truncations $y_{\leq q}$ and $y_{>q}$, and the clamps $\clamp_I$ and $\clamp_r$ of \lk{convention.24.1.1}{Convention\nobreakspace 24.1.1\null }, and the cubes $D_R=[-R,R]^n$ and clamps $\clamp_D$ onto boxes $D$ of \lk{notation.17.1.2}{Notation\nobreakspace 17.1.2\null }.
For $n=0$, the only box is $D_R=\R^0$, and $\clamp_{D_R}=\id_{\R^0}$.
For a stratification $F$ of $\R^n\times B$ and $L>0$, the \emph{outward dilation} of $F$ by $L$ is $L\cdot F=(L^{-1}\id_{\R^n}\times\id_B)^*F$.
\end{notation}

The inner family of the shell zoom is determined by its restriction to a cube, in the sense of the following lemma.

\begin{lemma}[Partitions pulled back along a box clamp]
\label{lem:gnerve-box-clamp}
Let $n\geq1$ and $R>0$, let $U$ be a topological space, and let $C_R=\clamp_{D_R}\times\id_U$, regarded as a map from $\R^n\times U$ to itself (\lk{notation.24.4.4}{Notation\nobreakspace 24.4.4\null }).
Let $E$ be a partition of $\R^n\times U$ into connected sets.
\begin{enumerate}[label=\textup{(\roman*)}]
  \item\ilb{item:gnerve-box-clamp-pointwise}
    We have $E=C_R^*E$ if and only if, for every $e\in\R^n\times U$, the points $e$ and $C_R(e)$ lie in the same piece of $E$ (\lk{definition.13.2.9}{Definition\nobreakspace 13.2.9\null }).
  \item\ilb{item:gnerve-box-clamp-continuation}
    If $U=\DSt{k}\times P$ for some $k\geq0$ and a parameter polytope $P$, and $F$ is a normal family on $D_R$ over $U$ (\lk{definition.17.1.5}{Definition\nobreakspace 17.1.5\null }), then $\operatorname{ext}(F)=C_R^*\operatorname{ext}(F)$ (\lk{construction.17.1.12}{Construction\nobreakspace 17.1.12\null }).
\end{enumerate}
Suppose that $E=C_R^*E$.
\begin{enumerate}[label=\textup{(\roman*)}, start=3]
  \item\ilb{item:gnerve-box-clamp-comparison}
    If $f,g\colon W\to\R^n\times U$ are continuous maps with $C_R\circ f=C_R\circ g$, then $f^*E=g^*E$.
  \item\ilb{item:gnerve-box-clamp-base-change}
    For every continuous map $h\colon U'\to U$, the partition $E'=(\id_{\R^n}\times h)^*E$ satisfies $E'=(\clamp_{D_R}\times\id_{U'})^*E'$.
  \item\ilb{item:gnerve-box-clamp-ends}
    Let $L>0$ and $1\leq i\leq n$.
    Two points of $\{y_i\geq LR\}$, or of $\{y_i\leq-LR\}$, that differ only in the coordinate $y_i$ lie in the same piece of $L\cdot E$.
  \item\ilb{item:gnerve-box-clamp-leading-coordinates}
    Let $L>0$, and let $U$ be an open subset of a row $S$ of $\DSt{k}\times P$.
    If $L\cdot E$ has a row chart of spatial dimension $a$ at $(y,b)$ (\lk{definition.13.2.16}{Definition\nobreakspace 13.2.16\null }), then $\abs{y_i}\leq LR$ for $1\leq i\leq n-a$.
\end{enumerate}
\end{lemma}
\begin{proof}[prf:gnerve-box-clamp]
For every $e=(y,b)$, the map $C_R$ is constant on the segment from $e$ to $C_R(e)$, since each coordinate of $y$ is constant on it, or decreases to $R$, or increases to $-R$.

\emph{Assertion~\lk{section*.2798}{\textup{{\textup  {(i)}}\null }}.}
If $e$ and $C_R(e)$ always lie in the same piece, then $C_R^{-1}(A)=A$ for every $A\in E$, and $E=C_R^*E$ because $A$ is connected.
Conversely, let $E=C_R^*E$, and let $A\in E$ be the piece containing $C_R(e)$.
The segment from $e$ to $C_R(e)$ lies in $C_R^{-1}(A)$, hence in one piece of $C_R^*E=E$.

\emph{Assertion~\lk{section*.2799}{\textup{{\textup  {(ii)}}\null }}.}
By \lk{section*.2072}{Lemma\nobreakspace 17.1.14\null \nobreakspace\textup{{\textup  {(ii)}}\null }}, $\operatorname{ext}(F)$ is invariant under translation in $y_i$ on $\{y_i\geq R\}$ and on $\{y_i\leq-R\}$ for every $1\leq i\leq n$.
Moving the coordinates of $y$ outside $[-R,R]$ to their clamps one at a time therefore stays in one piece, and~\lk{section*.2798}{\textup{{\textup  {(i)}}\null }} applies.

\emph{Assertions~\lk{section*.2800}{\textup{{\textup  {(iii)}}\null }} and~\lk{section*.2801}{\textup{{\textup  {(iv)}}\null }}.}
By~\lk{section*.2798}{\textup{{\textup  {(i)}}\null }}, every $A\in E$ satisfies
\[
  f^{-1}(A)=(C_R\circ f)^{-1}(A)=(C_R\circ g)^{-1}(A)=g^{-1}(A),
\]
and taking connected components gives~\lk{section*.2800}{\textup{{\textup  {(iii)}}\null }}.
For $(y,b')\in\R^n\times U'$, the map $\id_{\R^n}\times h$ sends the segment from $(y,b')$ to $(\clamp_{D_R}(y),b')$ into one piece of $E$ by~\lk{section*.2798}{\textup{{\textup  {(i)}}\null }}.
Hence this segment lies in one piece of $E'$, and~\lk{section*.2798}{\textup{{\textup  {(i)}}\null }} gives~\lk{section*.2801}{\textup{{\textup  {(iv)}}\null }}.

\emph{Assertions~\lk{section*.2802}{\textup{{\textup  {(v)}}\null }} and~\lk{section*.2803}{\textup{{\textup  {(vi)}}\null }}.}
After multiplication of $y$ by $L^{-1}$, the two points in~\lk{section*.2802}{\textup{{\textup  {(v)}}\null }} have the same image under $C_R$, so they lie in the same piece of $L\cdot E$ by~\lk{section*.2798}{\textup{{\textup  {(i)}}\null }}.
In~\lk{section*.2803}{\textup{{\textup  {(vi)}}\null }}, let $A$ be the stratum of $L\cdot E$ containing $(y,b)$ and let $W$ be the image of the row chart.
The projection $(\last_a,\pr_S)$ is injective on $A\cap W$, the image of the zero section.
If $\abs{y_i}>LR$ for some $i\leq n-a$, then $A\cap W$ contains a nondegenerate segment through $(y,b)$ parallel to the $i$-th coordinate axis by~\lk{section*.2802}{\textup{{\textup  {(v)}}\null }}, and $(\last_a,\pr_S)$ is constant on it, a contradiction.
\end{proof}

We first fix the constants, scalings, and radii from which the shell zoom is built.

\begin{convention}[Shell constants]
\label{conv:gnerve-shell-constants}
Throughout this section, given $n\geq1$, $R>0$, and $\eta\in(0,1/8)$, we use \lk{notation.24.4.4}{Notation\nobreakspace 24.4.4\null } and put
\[
  \alpha=\frac{\eta}{16}\in\Bigl(0,\frac{1}{128}\Bigr),
  \qquad
  \lambda=1+\alpha,
  \qquad
  h_m=\frac{\alpha\eta}{16}R\lambda^m\qquad(m\geq0).
\]
\end{convention}

\begin{construction}[Clamped scalings]
\label{con:gnerve-clamped-scalings}
Under \lk{convention.24.4.6}{Convention\nobreakspace 24.4.6\null }, for $r\in[0,\infty)$ and $u,y\in\R$, define
\[
  \phi_+^{(\alpha)}(u,r)=u+\alpha\clamp_r(u),
  \qquad
  \phi_-^{(\alpha)}(y,r)=y-\alpha\clamp_r(\lambda^{-1}y),
\]
and put $\phi_+^{(\alpha)}(u,\infty)=\lambda u$ and $\phi_-^{(\alpha)}(y,\infty)=\lambda^{-1}y$.
For $y=(y_1,\ldots,y_n)\in\R^n$ and $r\in[0,\infty]$, define
\[
  \phi_\pm^{(\alpha)}(y,r)=\bigl(\phi_\pm^{(\alpha)}(y_1,r),\ldots,\phi_\pm^{(\alpha)}(y_n,r)\bigr).
\]
\end{construction}

\begin{construction}[Dyadic schedules, scale function, and shell radii]
\label{con:gnerve-shell-schedules}
Under \lk{convention.24.4.6}{Convention\nobreakspace 24.4.6\null }:
\begin{enumerate}[label=\textup{(\arabic*)}]
  \item\ilb{item:gnerve-shell-schedules-dyadic}
    Define $u_{\mathrm{std}}\colon[0,1]\to[0,1]$ and $r_{\mathrm{std}}\colon[0,1]\to[0,\infty]$ as follows.
    \begin{enumerate}[label=\textup{(\alph*)}]
      \item\ilb{item:gnerve-shell-schedules-scale}
      \[
        u_{\mathrm{std}}(s)=
        \left\{\begin{equations*}[l'l][t]
          1, & 0\leq s\leq\tfrac18,\\
          2-8s, & \tfrac18\leq s\leq\tfrac14,\\
          0, & \tfrac14\leq s\leq1.
        \end{equations*}\right.
      \]
      \item\ilb{item:gnerve-shell-schedules-radius}
      \[
        r_{\mathrm{std}}(s)=
        \left\{\begin{equations*}[l'l][t]
          \infty, & 0\leq s\leq\tfrac12,\\
          \text{affine from }2^{j+1}-1\text{ to }2^j-1, & s\in\bigl[\tfrac12+2^{-j-3},\,\tfrac12+2^{-j-2}\bigr]\quad(j\geq0),\\
          0, & \tfrac34\leq s\leq1.
        \end{equations*}\right.
      \]
    \end{enumerate}
    For $K\geq0$, put $I_K=[2^{-K-1},2^{-K}]$ and define, for $w\in I_K$,
    \[
      s_K(w)=2^{K+1}w-1\in[0,1],
      \qquad
      u_K(w)=u_{\mathrm{std}}\bigl(s_K(w)\bigr),
      \qquad
      r_K(w)=r_{\mathrm{std}}\bigl(s_K(w)\bigr).
    \]
  \item\ilb{item:gnerve-shell-schedules-scale-function}
    Define $L\colon(0,1]\to[1,\infty)$ on the half-open partition $(0,1]=\bigsqcup_{K\geq0}(2^{-K-1},2^{-K}]$ by
    \[
      L(w)=\bigl(1-u_K(w)\bigr)\lambda^K+u_K(w)\lambda^{K+1}
      \qquad\bigl(K\geq0,\ w\in(2^{-K-1},2^{-K}]\bigr).
    \]
  \item\ilb{item:gnerve-shell-schedules-shell-radii}
    For $K\geq0$, $w\in I_K$, and $0\leq m\leq K$, define
    \[
      a_0(w)=R\Bigl(1+\frac{\eta}{4}\Bigr)L(w),
      \qquad
      a_m(w)=a_0(w)+\frac{\eta}{8}R(\lambda^m-1).
    \]
\end{enumerate}
\end{construction}

\begin{lemma}[Clamped scalings are PL homeomorphisms intertwining box clamps]
\label{lem:gnerve-clamped-scaling}
Under \lk{convention.24.4.6}{Convention\nobreakspace 24.4.6\null }, \lk{construction.24.4.7}{Construction\nobreakspace 24.4.7\null }, and \lk{construction.24.4.8}{Construction\nobreakspace 24.4.8\null }:
\begin{enumerate}[label=\textup{(\roman*)}]
  \item\ilb{item:gnerve-clamped-scaling-inverse-homeomorphisms} For every $r\in[0,\infty]$, the maps $\phi_+^{(\alpha)}(-,r)$ and $\phi_-^{(\alpha)}(-,r)$ are mutually inverse odd strictly increasing PL homeomorphisms of $\R$.
  \item\ilb{item:gnerve-clamped-scaling-values-bounds} For every $r\in[0,\infty]$ and every $y\in\R$,
  \[
    \phi_-^{(\alpha)}(y,0)=y,
    \qquad
    \phi_-^{(\alpha)}(y,r)=\lambda^{-1}y\quad(\abs{y}\leq\lambda r),
    \qquad
    \lambda^{-1}\abs{y}\leq\abs[\big]{\phi_-^{(\alpha)}(y,r)}\leq\abs{y}.
  \]
  \item\ilb{item:gnerve-clamped-scaling-lipschitz-bounds} For every $r\in[0,\infty]$, the map $\phi_-^{(\alpha)}(-,r)$ is $1$-Lipschitz in $y$ and $\phi_+^{(\alpha)}(-,r)$ is $\lambda$-Lipschitz in $u$; moreover, for every $y,u\in\R$, both $\phi_-^{(\alpha)}(y,-)$ and $\phi_+^{(\alpha)}(u,-)$ are $\alpha$-Lipschitz in $r\in[0,\infty)$.
  \item\ilb{item:gnerve-clamped-scaling-compatibility-box-clamping} For every $m\geq0$, every $r\in[R\lambda^m,\infty]$, and every $y\in\R^n$,
  \[
    \clamp_{D_{R\lambda^m}}\bigl(\phi_-^{(\alpha)}(y,r)\bigr)=\lambda^{-1}\clamp_{D_{R\lambda^{m+1}}}(y).
  \]
  \item\ilb{item:gnerve-clamped-scaling-continued-families} Let $U$ be a topological space, let $E$ be a partition of $\R^n\times U$ into connected sets with $E=(\clamp_{D_R}\times\id_U)^*E$ (\lk{lemma.24.4.5}{Lemma\nobreakspace 24.4.5\null }), let $m\geq0$, and let $r\colon U\to[R\lambda^m,\infty]$ be continuous.
  Then
  \[
    \phi_-^{(\alpha)}(-,r)^*(\lambda^m\cdot E)=\lambda^{m+1}\cdot E,
  \]
  where $\phi_-^{(\alpha)}(-,r)$ denotes the map $(y,b)\mapsto(\phi_-^{(\alpha)}(y,r(b)),b)$.
  \item\ilb{item:gnerve-clamped-scaling-locally-finite-shell-homeomorphisms} For every $K\geq0$, the map $(y,w)\mapsto(\phi_-^{(\alpha)}(y,r_K(w)),w)$ is a locally finite PL homeomorphism of $\R^n\times I_K$ over $I_K$, and for each $w\in I_K$ the map $\phi_-^{(\alpha)}(-,r_K(w))$ is affine on each of at most $3^n$ convex polyhedra covering $\R^n$.
\end{enumerate}
\end{lemma}
\begin{proof}[prf:gnerve-clamped-scaling]
For $r\in[0,\infty)$, unwinding $\clamp_r$ gives the three-piece formulas
\[
  \phi_+^{(\alpha)}(u,r)=
  \left\{\begin{equations*}[l'l][t]
    \lambda u, & \abs{u}\leq r,\\
    u+\alpha r, & u\geq r,\\
    u-\alpha r, & u\leq-r,
  \end{equations*}\right.
  \qquad
  \phi_-^{(\alpha)}(y,r)=
  \left\{\begin{equations*}[l'l][t]
    \lambda^{-1}y, & \abs{y}\leq\lambda r,\\
    y-\alpha r, & y\geq\lambda r,\\
    y+\alpha r, & y\leq-\lambda r.
  \end{equations*}\right.
\]

\emph{Assertions~\lk{section*.2810}{\textup{{\textup  {(i)}}\null }} and~\lk{section*.2811}{\textup{{\textup  {(ii)}}\null }}.}
For $r=\infty$ both maps are linear.
For $r<\infty$, the map $\phi_+^{(\alpha)}(-,r)$ sends $[-r,r]$, $[r,\infty)$, and $(-\infty,-r]$ onto $[-\lambda r,\lambda r]$, $[\lambda r,\infty)$, and $(-\infty,-\lambda r]$ with slopes $\lambda$, $1$, and $1$, and $\phi_-^{(\alpha)}(-,r)$ inverts it on each piece.
The identities $\phi_-^{(\alpha)}(y,0)=y$ and $\phi_-^{(\alpha)}(y,r)=\lambda^{-1}y$ for $\abs{y}\leq\lambda r$ are immediate.
If $y\geq\lambda r$, then $\alpha r\leq\alpha\lambda^{-1}y=(1-\lambda^{-1})y$, so $\lambda^{-1}y\leq y-\alpha r\leq y$; oddness gives the case $y\leq-\lambda r$.

\emph{Assertion~\lk{section*.2812}{\textup{{\textup  {(iii)}}\null }}.}
In the display, $\phi_-^{(\alpha)}(-,r)$ has slopes $\lambda^{-1}$ and $1$, $\phi_+^{(\alpha)}(-,r)$ has slopes $\lambda$ and $1$, and both have slopes $0$ and $\pm\alpha$ in $r$.

\emph{Assertion~\lk{section*.2813}{\textup{{\textup  {(iv)}}\null }}.}
We argue coordinatewise.
If $\abs{y_i}\leq R\lambda^{m+1}=\lambda R\lambda^m\leq\lambda r$, then $\phi_-^{(\alpha)}(y_i,r)=\lambda^{-1}y_i\in[-R\lambda^m,R\lambda^m]$ by~\lk{section*.2811}{\textup{{\textup  {(ii)}}\null }}.
If $y_i>R\lambda^{m+1}$, then strict monotonicity gives
\[
  \phi_-^{(\alpha)}(y_i,r)>\phi_-^{(\alpha)}(R\lambda^{m+1},r)=R\lambda^m,
\]
and oddness gives $\phi_-^{(\alpha)}(y_i,r)<-R\lambda^m$ when $y_i<-R\lambda^{m+1}$.

\emph{Assertion~\lk{section*.2814}{\textup{{\textup  {(v)}}\null }}.}
The map $\phi_-^{(\alpha)}(-,r)$ is continuous, since $\phi_-^{(\alpha)}(y,r(b))=\lambda^{-1}y$ whenever $\norm{y}_\infty\leq\lambda r(b)$.
Rescaling~\lk{section*.2813}{\textup{{\textup  {(iv)}}\null }} by $\lambda^{-m}$ gives, for $(y,b)\in\R^n\times U$,
\[
  \begin{aligned}
    \clamp_{D_R}\bigl(\lambda^{-m}\phi_-^{(\alpha)}(y,r(b))\bigr)
    &=\lambda^{-m}\clamp_{D_{R\lambda^m}}\bigl(\phi_-^{(\alpha)}(y,r(b))\bigr)\\
    &=\lambda^{-m-1}\clamp_{D_{R\lambda^{m+1}}}(y)
    =\clamp_{D_R}(\lambda^{-m-1}y).
  \end{aligned}
\]
Thus the maps $(y,b)\mapsto(\lambda^{-m}\phi_-^{(\alpha)}(y,r(b)),b)$ and $(y,b)\mapsto(\lambda^{-m-1}y,b)$ have the same composite with $\clamp_{D_R}\times\id_U$.
By \lk{section*.2800}{Lemma\nobreakspace 24.4.5\null \nobreakspace\textup{{\textup  {(iii)}}\null }}, they pull $E$ back to the same partition.
The first pullback is $\phi_-^{(\alpha)}(-,r)^*(\lambda^m\cdot E)$, since $(y,b)\mapsto(\lambda^{-m}y,b)$ is a homeomorphism, and the second is $\lambda^{m+1}\cdot E$ (\lk{notation.24.4.4}{Notation\nobreakspace 24.4.4\null }).

\emph{Assertion~\lk{section*.2815}{\textup{{\textup  {(vi)}}\null }}.}
Let $M>0$, and choose $j\geq0$ with $2^j-1\geq M$.
If $s_K(w)\leq\tfrac12+2^{-j-2}$, then $r_K(w)\geq2^j-1\geq M$ (\lk{section*.2807}{Construction\nobreakspace 24.4.8\null \nobreakspace\textup{{\textup  {(1)}}\null }\nobreakspace\textup{{\textup  {(b)}}\null }}), so $\phi_-^{(\alpha)}(y,r_K(w))=\lambda^{-1}y$ and $\phi_+^{(\alpha)}(z,r_K(w))=\lambda z$ for $y,z\in[-M,M]^n$.
The rest of $I_K$ is covered by finitely many closed intervals on which $r_K$ is affine.
Over each of them, $(y,w)\mapsto(\phi_-^{(\alpha)}(y,r_K(w)),w)$ is affine on each of the finitely many convex regions cut out by the hyperplanes $y_i=\pm\lambda r_K(w)$, and its inverse $(z,w)\mapsto(\phi_+^{(\alpha)}(z,r_K(w)),w)$ is affine on those cut out by $z_i=\pm r_K(w)$.
Hence both maps are PL on $[-M,M]^n\times I_K$ for every $M>0$, and therefore on $\R^n\times I_K$ (\lk{section*.1265}{Lemma\nobreakspace 11.1.38\null \nobreakspace\textup{{\textup  {(i)}}\null }}).
For fixed $w$, each coordinate of $\phi_-^{(\alpha)}(-,r_K(w))$ is affine on each of the three intervals of the display, so $\phi_-^{(\alpha)}(-,r_K(w))$ is affine on each of the at most $3^n$ products of these intervals.
\end{proof}

\begin{lemma}[The scale function is monotone and the shell intervals are disjoint]
\label{lem:gnerve-shell-radii}
Under \lk{convention.24.4.6}{Convention\nobreakspace 24.4.6\null } and \lk{construction.24.4.8}{Construction\nobreakspace 24.4.8\null }, let $K\geq0$.
\begin{enumerate}[label=\textup{(\roman*)}]
  \item\ilb{item:gnerve-shell-radii-scheduling-intervals}
    On $I_K=[2^{-K-1},2^{-K}]$, the schedules $u_K$ and $r_K$ take the following values:
    \begin{center}
    \begin{tabular}{lll}
      Subinterval of $I_K$ & $u_K$ & $r_K$ \\ \hline
      $[2^{-K-1},\,\tfrac{9}{16}2^{-K}]$ & $1$ & $\infty$ \\
      $[\tfrac{9}{16}2^{-K},\,\tfrac58 2^{-K}]$ & affine from $1$ to $0$ & $\infty$ \\
      $[\tfrac58 2^{-K},\,\tfrac34 2^{-K}]$ & $0$ & $\infty$ \\
      $[\tfrac34 2^{-K},\,\tfrac78 2^{-K}]$ & $0$ & decreases from $\infty$ to $0$ \\
      $[\tfrac78 2^{-K},\,2^{-K}]$ & $0$ & $0$
    \end{tabular}
    \end{center}
  \item\ilb{item:gnerve-shell-radii-continuity-bounds-scale}
    The scale function $L\colon(0,1]\to[1,\infty)$ is continuous and nonincreasing, satisfies $L(1)=1$ and $\plainlim_{w\to0^+}L(w)=\infty$, agrees with $(1-u_K(w))\lambda^K+u_K(w)\lambda^{K+1}$ on all of $I_K$, satisfies $\lambda^K\leq L(w)\leq\lambda^{K+1}$ on $I_K$, and equals $\lambda^{K+1}$ on $[\tfrac78 2^{-K-1},\tfrac{9}{16}2^{-K}]$.
  \item\ilb{item:gnerve-shell-radii-growth-bounds-innermost-radius}
    The radius function $a_0\colon(0,1]\to[R(1+\tfrac\eta4),\infty)$ is continuous and nonincreasing with $\plainlim_{w\to0^+}a_0(w)=\infty$, and for all $w\in I_K$ and $0\leq m\leq K$,
    \begin{equations*}[rL]
      R\lambda^{m+1}\leq R\lambda^{K+1}&=R\lambda^K\Bigl(1+\frac{\eta}{16}\Bigr)<R\lambda^K\Bigl(1+\frac{\eta}{4}\Bigr)\leq a_0(w)\leq a_m(w),\\
      a_{m+1}(w)-a_m(w)&=\frac{\eta}{8}R\alpha\lambda^m=2h_m>h_m\qquad(0\leq m\leq K-1),\\
      a_K(w)+h_K&<R\lambda^{K+1}\Bigl(1+\frac{3\eta}{8}+\frac{\eta^2}{256}\Bigr)<R\lambda^{K+1}\Bigl(1+\frac{\eta}{2}\Bigr)\\
      &<R\lambda^{K+1}\Bigl(1+\frac{9\eta}{16}\Bigr)<R\lambda^K\Bigl(1+\frac{3\eta}{4}\Bigr).
    \end{equations*}
    In particular, the intervals $[a_m(w),a_m(w)+h_m]$ ($0\leq m\leq K$) and $[R\lambda^{K+1}(1+\tfrac12\eta),\infty)$ are pairwise disjoint.
\end{enumerate}
\end{lemma}
\begin{proof}[prf:gnerve-shell-radii]
\emph{Assertion~\lk{section*.2817}{\textup{{\textup  {(i)}}\null }}.}
The map $s_K$ sends $2^{-K-1}$, $\tfrac{9}{16}2^{-K}$, $\tfrac58 2^{-K}$, $\tfrac34 2^{-K}$, $\tfrac78 2^{-K}$, and $2^{-K}$ to $0$, $\tfrac18$, $\tfrac14$, $\tfrac12$, $\tfrac34$, and $1$.
On $(\tfrac12,\tfrac34]$, the affine pieces of $r_{\mathrm{std}}$ decrease, and their values $2^j-1$ at the common endpoints $\tfrac12+2^{-j-2}$ tend to $\infty$ towards $\tfrac12$.

\emph{Assertion~\lk{section*.2818}{\textup{{\textup  {(ii)}}\null }}.}
At $w=2^{-K-1}\in(2^{-K-2},2^{-K-1}]$, we have $s_{K+1}(w)=1$ and $u_{K+1}(w)=0$, so $L(2^{-K-1})=\lambda^{K+1}$; on the right, $s_K(2^{-K-1})=0$ and $u_K(2^{-K-1})=1$, so $(1-u_K)\lambda^K+u_K\lambda^{K+1}$ also evaluates to $\lambda^{K+1}$.
Hence $L$ agrees with $(1-u_K)\lambda^K+u_K\lambda^{K+1}$ on the closed interval $I_K$, and is continuous because each $u_K$ is.
Since $s_K$ is increasing and $u_{\mathrm{std}}$ is nonincreasing, $L$ is nonincreasing on each $I_K$, hence on $(0,1]$.
On $I_K$, $L(w)$ is a convex combination of $\lambda^K$ and $\lambda^{K+1}$, so $\lambda^K\leq L(w)\leq\lambda^{K+1}$, and therefore $\plainlim_{w\to0^+}L(w)=\infty$.
We have $L(1)=\lambda^0=1$ because $u_0(1)=0$.
By~\lk{section*.2817}{\textup{{\textup  {(i)}}\null }} for $K$ and $K+1$, $L=\lambda^{K+1}$ on $[2^{-K-1},\tfrac{9}{16}2^{-K}]$ and on $[\tfrac78 2^{-K-1},2^{-K-1}]$.

\emph{Assertion~\lk{section*.2819}{\textup{{\textup  {(iii)}}\null }}.}
The claims on $a_0=R(1+\tfrac\eta4)L$ follow from~\lk{section*.2818}{\textup{{\textup  {(ii)}}\null }}.
The first displayed line uses $m\leq K$, $\lambda=1+\tfrac{\eta}{16}$, $L(w)\geq\lambda^K$, and $\lambda^m\geq1$.
The second uses $\lambda^{m+1}-\lambda^m=\alpha\lambda^m$ and $h_m=\tfrac{\alpha\eta}{16}R\lambda^m$.
The third uses $L(w)\leq\lambda^{K+1}$, $\lambda^K\leq\lambda^{K+1}$, $\tfrac{\alpha\eta}{16}=\tfrac{\eta^2}{256}$, $\lambda=1+\tfrac{\eta}{16}$, and $\eta<\tfrac18$.
Disjointness follows from the second and third lines.
\end{proof}

The shell zoom glues an inner family $E_{\mathrm{in}}$ to an outer family $E_{\mathrm{out}}$ along the following data.

\begin{definition}[Shell-zoom data]
\label{def:gnerve-shell-zoom-data}
Let $n\geq1$, $k\geq0$, $R>0$, $\eta\in(0,1/8)$, and $\Lambda_{\mathrm{in}},\Lambda_{\mathrm{out}}\geq0$, let $P$ be a parameter polytope, and put $B_0=\DSt{k}\times P$.
We use \lk{notation.24.4.4}{Notation\nobreakspace 24.4.4\null }.
For an open subset $V\subseteq B_0$ and $\Lambda\geq0$, a \emph{$\Lambda$-tame flagged-stratified family} on $\R^n\times V$ is a flagged-stratified partition of $\R^n\times V$ (\lk{definition.13.2.25}{Definition\nobreakspace 13.2.25\null }) whose restriction to every row admits a row chart with slopes at most $\Lambda$ at every point (\lk{definition.24.1.12}{Definition\nobreakspace 24.1.12\null }).
\emph{Shell-zoom data} on $B_0$ with constants $(R,\eta,\Lambda_{\mathrm{in}},\Lambda_{\mathrm{out}})$ are a tuple $(w,U_{\mathrm{in}},E_{\mathrm{in}},E_{\mathrm{out}})$ of:
\begin{enumerate}[label=\textup{(\arabic*)}]
  \item\ilb{item:gnerve-shell-zoom-data-parameter-inner-parameter-region} a PL map $w\colon B_0\to[0,1]$ and an open subset $U_{\mathrm{in}}\subseteq B_0$ containing $\{0<w\leq\tfrac{15}{16}\}$;
  \item\ilb{item:gnerve-shell-zoom-data-tame-inner-family} a $\Lambda_{\mathrm{in}}$-tame flagged-stratified family $E_{\mathrm{in}}$ on $\R^n\times U_{\mathrm{in}}$ with finite polyhedral fibres and $E_{\mathrm{in}}=(\clamp_{D_R}\times\id_{U_{\mathrm{in}}})^*E_{\mathrm{in}}$ (\lk{lemma.24.4.5}{Lemma\nobreakspace 24.4.5\null });
  \item\ilb{item:gnerve-shell-zoom-data-tame-outer-family-overlap-agreement} a $\Lambda_{\mathrm{out}}$-tame flagged-stratified family $E_{\mathrm{out}}$ on $\R^n\times\{w>0\}$ with finite polyhedral fibres such that $E_{\mathrm{out}}=E_{\mathrm{in}}$ on $D_{R(1+\frac34\eta)}\times(U_{\mathrm{in}}\cap\{w>0\})$.
\end{enumerate}
\end{definition}

The shell zoom is given on closed pieces by pullbacks of its two inputs along different maps.
Partitions that agree on the overlaps of closed pieces need not glue, so we glue functions instead: the row and the relative spatial dimension of the input strata.

\begin{notation}[Dimension labels]
\label{not:gnerve-dimension-labels}
Let $u$ be a map from a topological space $Y$ to a set.
As in \lk{definition.11.2.6}{Definition\nobreakspace 11.2.6\null }, the \emph{label loci} of $u$ are its nonempty fibres, and the \emph{component partition} of $u$ consists of the connected components of its label loci.
Let $n,k\geq0$, let $P$ be a parameter polytope, let $U\subseteq\R^n\times\DSt{k}\times P$ be open, and let $E$ be a flagged-stratified partition of $U$ (\lk{definition.13.2.25}{Definition\nobreakspace 13.2.25\null }).
The \emph{dimension label map} of $E$ is
\[
  d_E\colon U\longrightarrow\N^2,
  \qquad
  d_E(x,b)=\bigl(j,a(A)\bigr),
\]
where $b\in\Row_j^k\times P$ and $a(A)$ is the relative spatial dimension of the piece $A$ of $E$ containing $(x,b)$ (\lk{notation.13.2.22}{Notation\nobreakspace 13.2.22\null }).
\end{notation}

\begin{lemma}[Flagged-stratified partitions are determined by their dimension labels]
\label{lem:gnerve-dimension-labels}
Let $n,k\geq0$, let $P$ be a parameter polytope, let $U\subseteq\R^n\times\DSt{k}\times P$ be open, and let $E$ be a flagged-stratified partition of $U$ with dimension label map $d_E$ (\lk{notation.24.4.12}{Notation\nobreakspace 24.4.12\null }).
\begin{enumerate}[label=\textup{(\roman*)}]
  \item\ilb{item:gnerve-dimension-labels-pullback}
    For every map $u$ from a topological space $Y$ to a set and every continuous map $h\colon W\to Y$, the component partition of $u\circ h$ is the component pullback along $h$ of the component partition of $u$ (\lk{definition.13.2.9}{Definition\nobreakspace 13.2.9\null }).
  \item\ilb{item:gnerve-dimension-labels-strata}
    The partition $E$ is the component partition of $d_E$.
  \item\ilb{item:gnerve-dimension-labels-restriction}
    Let $\mathcal P$ be the component partition of a map $d$ on a topological space $Y$, let $W\subseteq Y$, and let $f\colon W\to U$ be a continuous map with $d|_W=d_E\circ f$.
    Then $\mathcal P|_W=f^*E$.
  \item\ilb{item:gnerve-dimension-labels-agreement}
    Let $E'$ be a flagged-stratified partition of an open subset $U'\subseteq\R^n\times\DSt{k}\times P$, and let $O\subseteq U\cap U'$ be open with $E|_O=E'|_O$.
    Then $d_E=d_{E'}$ on $O$.
  \item\ilb{item:gnerve-dimension-labels-base-change}
    Let $f\colon P'\to P$ be a PL map of parameter polytopes, and put $g=\id_{\DSt{k}}\times f$ and $G=\id_{\R^n}\times g$.
    Then $G^*E$ is a flagged-stratified partition of $G^{-1}(U)$ with $d_{G^*E}=d_E\circ G$, and its fibre at every $b'\in\DSt{k}\times P'$ is the fibre of $E$ at $g(b')$.
    If moreover $U=\R^n\times V$ and $E$ is a $\Lambda$-tame flagged-stratified family on $U$ (\lk{definition.24.4.11}{Definition\nobreakspace 24.4.11\null }), then $G^*E$ is a $\Lambda$-tame flagged-stratified family on $\R^n\times g^{-1}(V)$.
\end{enumerate}
\end{lemma}
\begin{proof}[prf:gnerve-dimension-labels]
\emph{Assertion~\lk{section*.2824}{\textup{{\textup  {(i)}}\null }}.}
Let $\alpha$ be a value of $u\circ h$.
The set $(u\circ h)^{-1}(\alpha)$ is the disjoint union of the sets $h^{-1}(C)$ over the components $C$ of $u^{-1}(\alpha)$.
Every connected subset of $(u\circ h)^{-1}(\alpha)$ has connected image in $u^{-1}(\alpha)$, hence lies in a single set $h^{-1}(C)$.
Therefore the components of $(u\circ h)^{-1}(\alpha)$ are the components of the nonempty sets $h^{-1}(C)$.

\emph{Assertion~\lk{section*.2825}{\textup{{\textup  {(ii)}}\null }}.}
By \lk{corollary.13.4.44}{Corollary\nobreakspace 13.4.44\null }, $(U,E)\in\PLStrat$ has the pieces of $E$ as strata.
All pieces with label $(j,a)$ have dimension $a+j+\dim P$ (\lk{notation.13.2.22}{Notation\nobreakspace 13.2.22\null }).
By \lk{section*.1297}{Proposition\nobreakspace 11.2.31\null \nobreakspace\textup{{\textup  {(ii)}}\null }}, none of them meets the closure of another, and their closures form a locally finite family.
Hence every piece $A$ with label $(j,a)$ and the union of the other pieces with this label are closed in $d_E^{-1}(j,a)$.
Thus $A$ is open and closed in $d_E^{-1}(j,a)$, and, being connected, it is a component of $d_E^{-1}(j,a)$.

\emph{Assertion~\lk{section*.2826}{\textup{{\textup  {(iii)}}\null }}.}
By~\lk{section*.2824}{\textup{{\textup  {(i)}}\null }} for the inclusion of $W$ and for $f$, and by~\lk{section*.2825}{\textup{{\textup  {(ii)}}\null }}, both $\mathcal P|_W$ and $f^*E$ are the component partition of $d|_W=d_E\circ f$.

\emph{Assertion~\lk{section*.2827}{\textup{{\textup  {(iv)}}\null }}.}
Let $e\in O$, let $A\in E$ and $A'\in E'$ contain $e$, and let $C$ be the component of $A\cap O$ containing $e$, which is also the component of $A'\cap O$ containing $e$.
The strata $A$ and $A'$ are PL manifolds with boundary of pure dimension (\lk{corollary.13.4.44}{Corollary\nobreakspace 13.4.44\null }, \lk{section*.1296}{Proposition\nobreakspace 11.2.31\null \nobreakspace\textup{{\textup  {(i)}}\null }}), hence locally connected, so $C$ is open in both.
Hence $\dim A=\dim C=\dim A'$, and since $A$ and $A'$ lie in the row of $e$, we get $d_E(e)=d_{E'}(e)$.

\emph{Assertion~\lk{section*.2828}{\textup{{\textup  {(v)}}\null }}.}
By \lk{section*.1466}{Lemma\nobreakspace 13.4.45\null \nobreakspace\textup{{\textup  {(i)}}\null }}, $E$ is a coordinate-flag row germ.
Let $e'\in G^{-1}(U)$ lie over the row $\Row_j^k\times P'$.
Then $G(e')$ lies over $\Row_j^k\times P$, and in row-reduction coordinates $G$ fixes all spatial and directed coordinates and applies $f$ to the parameter.
Hence $G$ is trailing for $E$ at $e'$ (\lk{definition.13.5.5}{Definition\nobreakspace 13.5.5\null }, with $n'=n$ and $k'=k$).
By \lk{lemma.13.5.9}{Lemma\nobreakspace 13.5.9\null }, $G^*E$ is a flagged-stratified partition of $G^{-1}(U)$ whose stratum through $e'$ has the relative spatial dimension of $E$ at $G(e')$, so $d_{G^*E}=d_E\circ G$.
The composite of $x\mapsto(x,b')$ with $G$ is $x\mapsto(x,g(b'))$, so the fibres agree by \lk{section*.1381}{Lemma\nobreakspace 13.3.3\null \nobreakspace\textup{{\textup  {(i)}}\null }}.

Now let $U=\R^n\times V$ and let $E$ be $\Lambda$-tame.
Let $S'$ be the row of $e'$, let $S$ be the row containing $g(S')$, and let $\varphi\colon V_0\times\Cone(L)\xrightarrow{\cong}W$ be a row chart of $E_S$ at $G(e')$ of spatial dimension $a$ with slopes at most $\Lambda$, so that $\varphi(V_0\times\{0\})=A\cap W$ for the stratum $A$ through $G(e')$.
By \lk{lemma.11.2.45}{Lemma\nobreakspace 11.2.45\null } for $s=\id_{\R^a}\times g|_{S'}\colon\R^a\times S'\to\R^a\times S$ and by \lk{section*.1381}{Lemma\nobreakspace 13.3.3\null \nobreakspace\textup{{\textup  {(i)}}\null }}, the map
\[
  \varphi'\colon V'_0\times\Cone(L)\longrightarrow\R^n\times S',
  \qquad
  \varphi'\bigl((v,b'),c\bigr)=\bigl(\pr_{\R^n}\varphi((v,g(b')),c),\,b'\bigr)
\]
is a cone chart of $(G^*E)_{S'}$ onto an open set $W'\ni e'$, where $V'_0$ is the component of $s^{-1}(V_0)$ containing $(\last_a x',b')$ for $e'=(x',b')$.
It satisfies $(\last_a,\pr_{S'})\circ\varphi'=\pr_{V'_0}$, and its zero section $G^{-1}(A)\cap W'$ is connected and contains $e'$, hence equals $A'\cap W'$ for the stratum $A'$ of $G^*E$ through $e'$.
Thus $\varphi'$ is a row chart (\lk{definition.13.2.16}{Definition\nobreakspace 13.2.16\null }).
Its leaves satisfy $\ell^{\varphi'}_{c,b'}\subseteq\ell^{\varphi}_{c,g(b')}$ (\lk{definition.24.1.11}{Definition\nobreakspace 24.1.11\null }), so it has slopes at most $\Lambda$ (\lk{definition.24.1.12}{Definition\nobreakspace 24.1.12\null }).
\end{proof}

\begin{construction}[Shell zoom]
\label{con:gnerve-shell-zoom}
Let $(w,U_{\mathrm{in}},E_{\mathrm{in}},E_{\mathrm{out}})$ be shell-zoom data on $B_0$ with constants $(R,\eta,\Lambda_{\mathrm{in}},\Lambda_{\mathrm{out}})$ (\lk{definition.24.4.11}{Definition\nobreakspace 24.4.11\null }), and use \lk{convention.24.4.6}{Convention\nobreakspace 24.4.6\null }, \lk{construction.24.4.7}{Construction\nobreakspace 24.4.7\null }, and \lk{construction.24.4.8}{Construction\nobreakspace 24.4.8\null } for $(R,\eta)$.
Write points of $\R^n\times B_0$ as $(y,b)$ and abbreviate $w(b)$ to $w$.
Put $\Omega=\R^n\times\bigl((U_{\mathrm{in}}\cap\{w=0\})\cup\{w>0\}\bigr)$ and
\begin{equations*}[rL]
  F_{\mathrm{out},0}&=\{w\geq\tfrac{15}{16}\},\\
  F_{\mathrm{core}}&=\{w\leq\tfrac{15}{16}\text{ and }(w=0\text{ or }\norm{y}_\infty\leq a_0(w))\}\cap\Omega,\\
  F_K&=\{w\in I_K\cap(0,\tfrac{15}{16}]\text{ and }\norm{y}_\infty\geq a_0(w)\}\qquad(K\geq0),
\end{equations*}
and put $F_{\mathrm{even}}=\bigcup_{m\geq0}F_{2m}$ and $F_{\mathrm{odd}}=\bigcup_{m\geq0}F_{2m+1}$.
For $K\geq0$, put
\[
  \rho_K(r,w)=\max\Bigl\{0,\ \min\Bigl\{r_K(w),\ R\lambda^K,\ \frac{16}{\alpha\eta}\bigl(r-a_K(w)\bigr)\Bigr\}\Bigr\}.
\]
For $0\leq m\leq K$, call
\[
  S_{K,m}=F_K\cap\{a_m(w)\leq\norm{y}_\infty\leq a_m(w)+h_m\}
\]
the \emph{$m$-th shell} of $F_K$.
For $m\geq0$, the dimension labels of the outward dilations $\lambda^m\cdot E_{\mathrm{in}}$ and $\lambda^m\cdot E_{\mathrm{out}}$ (\lk{notation.24.4.12}{Notation\nobreakspace 24.4.12\null }, \lk{notation.24.4.4}{Notation\nobreakspace 24.4.4\null }) are
\[
  d^m_{\mathrm{in}}(y,b)=d_{E_{\mathrm{in}}}(\lambda^{-m}y,b)\quad(b\in U_{\mathrm{in}}),
  \qquad
  d^m_{\mathrm{out}}(y,b)=d_{E_{\mathrm{out}}}(\lambda^{-m}y,b)\quad(w(b)>0).
\]
The following formulas define a label map $d$ on each piece (\lk{figure.24.2}{Figure\nobreakspace 24.2\null }); \lk{lemma.24.4.17}{Lemma\nobreakspace 24.4.17\null } shows that they agree on all overlaps.
The \emph{shell zoom} $\mathcal Z=\Zoom_{\mathrm{shell}}(E_{\mathrm{in}},E_{\mathrm{out}},w;R,\eta)$ is the component partition of the resulting map $d\colon\Omega\to\N^2$.
\begin{enumerate}[label=\textup{(\arabic*)}]
  \item\ilb{item:gnerve-shell-zoom-outer-piece} On $F_{\mathrm{out},0}$, $d=d^0_{\mathrm{out}}$.
  \item\ilb{item:gnerve-shell-zoom-core} On $F_{\mathrm{core}}$, $d=d^0_{\mathrm{in}}$.
  \item\ilb{item:gnerve-shell-zoom-dyadic} On $F_K$ ($K\geq0$), $d$ is given by the following formulas.
  \begin{enumerate}[label=\textup{(\alph*)}]
    \item\ilb{item:gnerve-shell-zoom-inner-transition-annuli} For $0\leq m\leq K-1$, on $S_{K,m}$,
    \[
      d(y,b)=d^m_{\mathrm{in}}\Bigl(\phi_-^{(\alpha)}\Bigl(y,\,\frac{16}{\alpha\eta}\bigl(\norm{y}_\infty-a_m(w)\bigr)\Bigr),\,b\Bigr).
    \]
    \item\ilb{item:gnerve-shell-zoom-between-shells} For $0\leq m\leq K-1$, on $\{a_m(w)+h_m\leq\norm{y}_\infty\leq a_{m+1}(w)\}$,
    \[
      d=d^{m+1}_{\mathrm{in}}.
    \]
    \item\ilb{item:gnerve-shell-zoom-outermost-transition} On $S_{K,K}$,
    \[
      d(y,b)=d^K_{\mathrm{in}}\bigl(\phi_-^{(\alpha)}\bigl(y,\,\rho_K(\norm{y}_\infty,w)\bigr),\,b\bigr).
    \]
    \item\ilb{item:gnerve-shell-zoom-intermediate-constant-scaling-annulus} On $\{a_K(w)+h_K\leq\norm{y}_\infty\leq R\lambda^{K+1}(1+\tfrac12\eta)\}$,
    \[
      d(y,b)=d^K_{\mathrm{in}}\bigl(\phi_-^{(\alpha)}\bigl(y,\min\{r_K(w),R\lambda^K\}\bigr),\,b\bigr).
    \]
    \item\ilb{item:gnerve-shell-zoom-outer-family-beyond-last} On $\{\norm{y}_\infty\geq R\lambda^{K+1}(1+\tfrac12\eta)\}$,
    \[
      d(y,b)=d^K_{\mathrm{out}}\bigl(\phi_-^{(\alpha)}\bigl(y,r_K(w)\bigr),\,b\bigr).
    \]
  \end{enumerate}
\end{enumerate}
\end{construction}

\begin{construction}[Shell charts]
\label{con:gnerve-shell-charts}
Let $(w,U_{\mathrm{in}},E_{\mathrm{in}},E_{\mathrm{out}})$ be shell-zoom data on $B_0$, and use \lk{convention.24.4.6}{Convention\nobreakspace 24.4.6\null }--\lk{construction.24.4.14}{Construction\nobreakspace 24.4.14\null }.
Let $K\geq0$ and $0\leq m\leq K$.
Define the clamping radius $\rho_{K,m}$ by
\[
  \rho_{K,m}(r,w)=
  \left\{\begin{equations*}[l'l][t]
    \max\Bigl\{0,\ \min\Bigl\{R\lambda^m,\ \frac{16}{\alpha\eta}\bigl(r-a_m(w)\bigr)\Bigr\}\Bigr\}, & 0\leq m<K,\\
    \rho_K(r,w), & m=K.
  \end{equations*}\right.
\]
Define the outer radius $a_m^-$ of the preceding shell and the inner radius $a_m^+$ of the following shell (or the outer threshold when $m=K$) by
\[
  a_m^-(w)=
  \left\{\begin{equations*}[l'l][t]
    0, & m=0,\\
    a_{m-1}(w)+h_{m-1}, & m\geq1,
  \end{equations*}\right.
  \qquad
  a_m^+(w)=
  \left\{\begin{equations*}[l'l][t]
    a_{m+1}(w), & m<K,\\
    R\lambda^{K+1}(1+\tfrac12\eta), & m=K,
  \end{equations*}\right.
\]
and set
\[
  A_{K,m}=\bigl\{(y,b):w(b)\in I_K\cap(0,\tfrac{15}{16}],\ a_m^-(w(b))\leq\norm{y}_\infty\leq a_m^+(w(b))\bigr\}.
\]
Put $\pi_K=\clamp_{I_K\cap(0,\frac{15}{16}]}$ (\lk{convention.24.1.1}{Convention\nobreakspace 24.1.1\null }).
For a nonempty $J\subseteq\{1,\ldots,n\}$, the \emph{shell chart} $H_J=H_J^{K,m}$ is the map on $\R^n\times B_0$ given by $H_J(y,b)=(z,b)$, where
\[
  z_j=y_j\quad(j\in J),
  \qquad
  z_i=\phi_-^{(\alpha)}\bigl(y_i,\,\rho_{K,m}(\norm{y_J}_\infty,\pi_K(w(b)))\bigr)\quad(i\notin J),
\]
and we put
\[
  A_{K,m}^J=\bigl\{(y,b)\in A_{K,m}:\abs{y_j}>R\lambda^{m+1}\text{ for all }j\in J,\ \norm{y}_\infty=\norm{y_J}_\infty\bigr\}.
\]
\end{construction}

The shells $S_{K,0},\ldots,S_{K,K}$ lie in the annulus $R\lambda^{K+1}<\norm{y}_\infty<R\lambda^K(1+\tfrac34\eta)$, on which $\lambda^K\cdot E_{\mathrm{in}}=\lambda^K\cdot E_{\mathrm{out}}$ (\lk{lemma.24.4.10}{Lemma\nobreakspace 24.4.10\null }, \lk{figure.24.2}{Figure\nobreakspace 24.2\null }).
On $S_{K,m}$ with $m<K$, the clamping radius grows from $0$ to $R\lambda^m$ with slope $\tfrac{16}{\alpha\eta}$ in $\norm{y}_\infty$.
On $S_{K,K}$ it is moreover capped by $r_K(w)$, so it ends at $\min\{R\lambda^K,r_K(w)\}$, possibly $0$, and its slope is still at most $\tfrac{16}{\alpha\eta}$.
Since $\alpha\cdot\tfrac{16}{\alpha\eta}=\tfrac{16}{\eta}$, the slopes of $\mathcal Z$ are bounded independently of $m$ and $K$ (\lk{proposition.24.4.21}{Proposition\nobreakspace 24.4.21\null }).

\begin{figure}[ht]
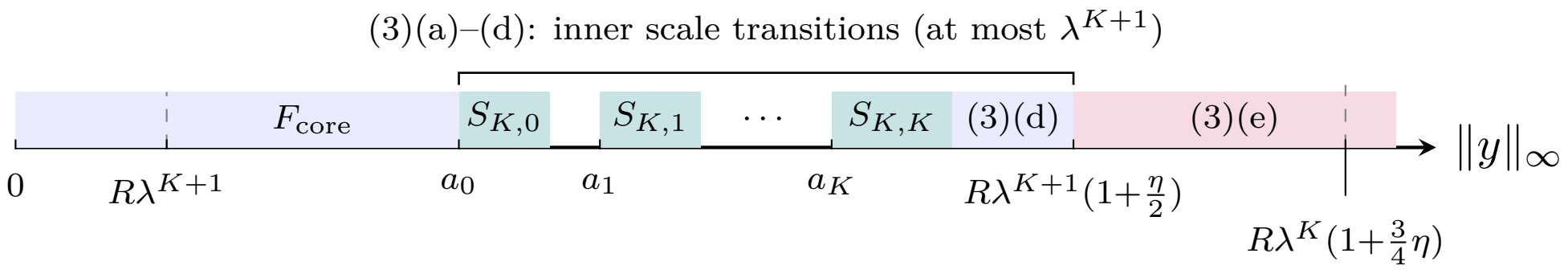

\centering
\dg{202}{372.16869pt}{66.89697pt}{0.0pt}
\caption{The pieces of the shell zoom (\lk{construction.24.4.14}{Construction\nobreakspace 24.4.14\null }) along the radius $\norm{y}_\infty$ at a parameter value $w\in I_K\cap(0,\tfrac{15}{16}]$; the shells $S_{K,m}$ lie in $(R\lambda^{K+1},R\lambda^K(1+\tfrac34\eta))$.}
\label{fig:gnerve-radial-bands}
\end{figure}

\begin{lemma}[Dimension labels of the dilated inputs]
\label{lem:gnerve-shell-input-labels}
Let $(w,U_{\mathrm{in}},E_{\mathrm{in}},E_{\mathrm{out}})$ be shell-zoom data on $B_0$, let $d^m_{\mathrm{in}}$ and $d^m_{\mathrm{out}}$ be as in \lk{construction.24.4.14}{Construction\nobreakspace 24.4.14\null }, let $m\geq0$, let $b\in U_{\mathrm{in}}$, and let $y,y'\in\R^n$.
\begin{enumerate}[label=\textup{(\roman*)}]
  \item\ilb{item:gnerve-shell-input-labels-agreement}
    If $w(b)>0$ and $\norm{y}_\infty<\lambda^mR(1+\tfrac34\eta)$, then $d^m_{\mathrm{in}}(y,b)=d^m_{\mathrm{out}}(y,b)$.
  \item\ilb{item:gnerve-shell-input-labels-clamp}
    If $\clamp_{D_{R\lambda^m}}(y)=\clamp_{D_{R\lambda^m}}(y')$, then $d^m_{\mathrm{in}}(y,b)=d^m_{\mathrm{in}}(y',b)$.
  \item\ilb{item:gnerve-shell-input-labels-scaling}
    If $R\lambda^m\leq r\leq\infty$, then $d^m_{\mathrm{in}}(\phi_-^{(\alpha)}(y,r),b)=d^{m+1}_{\mathrm{in}}(y,b)$.
  \item\ilb{item:gnerve-shell-input-labels-leading-coordinates}
    If $a$ is the second entry of $d^m_{\mathrm{in}}(y,b)$, then $\abs{y_i}\leq R\lambda^m$ for $1\leq i\leq n-a$.
\end{enumerate}
\end{lemma}
\begin{proof}[prf:gnerve-shell-input-labels]
\emph{Assertion~\lk{section*.2838}{\textup{{\textup  {(i)}}\null }}.}
By \lk{section*.2823}{Definition\nobreakspace 24.4.11\null \nobreakspace\textup{{\textup  {(3)}}\null }} and \lk{section*.1381}{Lemma\nobreakspace 13.3.3\null \nobreakspace\textup{{\textup  {(i)}}\null }}, $E_{\mathrm{in}}$ and $E_{\mathrm{out}}$ have the same restriction to the open set $\operatorname{int}(D_{R(1+\frac34\eta)})\times(U_{\mathrm{in}}\cap\{w>0\})$, which contains $(\lambda^{-m}y,b)$.
Hence \lk{section*.2827}{Lemma\nobreakspace 24.4.13\null \nobreakspace\textup{{\textup  {(iv)}}\null }} applies.

\emph{Assertion~\lk{section*.2839}{\textup{{\textup  {(ii)}}\null }}.}
Since $\clamp_{D_R}(\lambda^{-m}y)=\lambda^{-m}\clamp_{D_{R\lambda^m}}(y)$, the points $(\lambda^{-m}y,b)$ and $(\lambda^{-m}y',b)$ have the same image under $\clamp_{D_R}\times\id_{U_{\mathrm{in}}}$.
By \lk{section*.2822}{Definition\nobreakspace 24.4.11\null \nobreakspace\textup{{\textup  {(2)}}\null }} and \lk{section*.2798}{Lemma\nobreakspace 24.4.5\null \nobreakspace\textup{{\textup  {(i)}}\null }}, both lie in the piece of $E_{\mathrm{in}}$ containing this image, so they have the same dimension label.

\emph{Assertion~\lk{section*.2840}{\textup{{\textup  {(iii)}}\null }}.}
By \lk{section*.2813}{Lemma\nobreakspace 24.4.9\null \nobreakspace\textup{{\textup  {(iv)}}\null }},
\[
  \clamp_{D_{R\lambda^m}}\bigl(\phi_-^{(\alpha)}(y,r)\bigr)=\lambda^{-1}\clamp_{D_{R\lambda^{m+1}}}(y)=\clamp_{D_{R\lambda^m}}(\lambda^{-1}y),
\]
so~\lk{section*.2839}{\textup{{\textup  {(ii)}}\null }} gives $d^m_{\mathrm{in}}(\phi_-^{(\alpha)}(y,r),b)=d^m_{\mathrm{in}}(\lambda^{-1}y,b)=d^{m+1}_{\mathrm{in}}(y,b)$.

\emph{Assertion~\lk{section*.2841}{\textup{{\textup  {(iv)}}\null }}.}
Let $S$ be the row of $B_0$ containing $b$.
The stratum of $E_{\mathrm{in}}$ through $(\lambda^{-m}y,b)$ has relative spatial dimension $a$, so the restriction of $E_{\mathrm{in}}$ to $\R^n\times(U_{\mathrm{in}}\cap S)$ has a row chart of spatial dimension $a$ there (\lk{corollary.13.4.44}{Corollary\nobreakspace 13.4.44\null }, \lk{lemma.13.2.17}{Lemma\nobreakspace 13.2.17\null }).
This restriction satisfies the clamp condition by \lk{section*.2801}{Lemma\nobreakspace 24.4.5\null \nobreakspace\textup{{\textup  {(iv)}}\null }}, so \lk{section*.2803}{Lemma\nobreakspace 24.4.5\null \nobreakspace\textup{{\textup  {(vi)}}\null }} with $L=1$ gives $\abs{\lambda^{-m}y_i}\leq R$ for $1\leq i\leq n-a$.
\end{proof}

\begin{lemma}[The shell zoom is well defined and interpolates $E_{\mathrm{in}}$ and $E_{\mathrm{out}}$]
\label{lem:gnerve-shell-zoom-glue}
Let $(w,U_{\mathrm{in}},E_{\mathrm{in}},E_{\mathrm{out}})$ be shell-zoom data on $B_0=\DSt{k}\times P$, and let $d$ and $\mathcal Z$ be its label map and shell zoom (\lk{construction.24.4.14}{Construction\nobreakspace 24.4.14\null }).
\begin{enumerate}[label=\textup{(\roman*)}]
  \item\ilb{item:gnerve-shell-zoom-glue-agreement-pieces}
    The formulas \lk{section*.2830}{\textup{{\textup  {(1)}}\null }}--\lk{section*.2832}{\textup{{\textup  {(3)}}\null }} of \lk{construction.24.4.14}{Construction\nobreakspace 24.4.14\null } for $d$ agree on all overlaps.
  \item\ilb{item:gnerve-shell-zoom-glue-fixed-inner-outer-regions}
    We have $d=d_{E_{\mathrm{in}}}$ and $\mathcal Z=E_{\mathrm{in}}$ on $F_{\mathrm{core}}$, hence on $D_{R(1+\frac14\eta)}\times(U_{\mathrm{in}}\cap\{w\leq\tfrac{15}{16}\})$ and on $\R^n\times(U_{\mathrm{in}}\cap\{w=0\})$.
  \item\ilb{item:gnerve-shell-zoom-glue-outer-region}
    We have $d=d_{E_{\mathrm{out}}}$ and $\mathcal Z=E_{\mathrm{out}}$ on $\R^n\times\{w\geq\tfrac78\}$.
  \item\ilb{item:gnerve-shell-zoom-glue-beyond-last-shell}
    For every $K\geq0$, on $F_K\cap\{\norm{y}_\infty\geq a_K(w)+h_K\}$ we have
    \[
      d(y,b)=d^K_{\mathrm{out}}\bigl(\phi_-^{(\alpha)}(y,r_K(w)),\,b\bigr),
    \]
    and $\mathcal Z$ has the same restriction there as $\phi_-^{(\alpha)}(-,r_K(w))^*(\lambda^K\cdot E_{\mathrm{out}})$.
\end{enumerate}
\end{lemma}
\begin{proof}[prf:gnerve-shell-zoom-glue]
\emph{Assertions~\lk{section*.2843}{\textup{{\textup  {(i)}}\null }} and~\lk{section*.2846}{\textup{{\textup  {(iv)}}\null }}.}
Fix $K\geq0$.
We check the overlaps of the pieces over $I_K$; every inner label below is evaluated over $U_{\mathrm{in}}$ by \lk{section*.2821}{Definition\nobreakspace 24.4.11\null \nobreakspace\textup{{\textup  {(1)}}\null }}.
\begin{enumerate}[label=\textup{(\arabic*)}]
  \item \emph{Boundaries of $S_{K,m}$ for $m<K$.}
  At $\norm{y}_\infty=a_m(w)$, the clamping radius $\tfrac{16}{\alpha\eta}(\norm{y}_\infty-a_m(w))$ vanishes and $\phi_-^{(\alpha)}(-,0)=\id$ (\lk{section*.2811}{Lemma\nobreakspace 24.4.9\null \nobreakspace\textup{{\textup  {(ii)}}\null }}); hence both adjacent formulas give $d^m_{\mathrm{in}}$.
  At $\norm{y}_\infty=a_m(w)+h_m$, we have $\tfrac{16}{\alpha\eta}h_m=R\lambda^m$, and \lk{section*.2840}{Lemma\nobreakspace 24.4.16\null \nobreakspace\textup{{\textup  {(iii)}}\null }} gives $d^m_{\mathrm{in}}(\phi_-^{(\alpha)}(y,R\lambda^m),b)=d^{m+1}_{\mathrm{in}}(y,b)$; hence both adjacent formulas give $d^{m+1}_{\mathrm{in}}$.
  \item \emph{Boundaries of $S_{K,K}$.}
  At $\norm{y}_\infty=a_K(w)$, we have $\rho_K=0$, so both adjacent formulas give $d^K_{\mathrm{in}}$.
  At $\norm{y}_\infty=a_K(w)+h_K$, we have $\tfrac{16}{\alpha\eta}h_K=R\lambda^K$, so $\rho_K=\min\{r_K(w),R\lambda^K\}$ and~\lk{section*.2835}{\textup{{\textup  {(3)}}\null }\nobreakspace \textup{{\textup  {(c)}}\null }} agrees with~\lk{section*.2836}{\textup{{\textup  {(3)}}\null }\nobreakspace \textup{{\textup  {(d)}}\null }}.
  \item \emph{Beyond the last shell.}
  Let $a_K(w)+h_K\leq\norm{y}_\infty<R\lambda^K(1+\tfrac34\eta)$, and put $r=r_K(w)$ and $r'=\min\{r,R\lambda^K\}$.
  By \lk{section*.2811}{Lemma\nobreakspace 24.4.9\null \nobreakspace\textup{{\textup  {(ii)}}\null }}, $\norm{\phi_-^{(\alpha)}(y,r)}_\infty\leq\norm{y}_\infty$, so \lk{section*.2838}{Lemma\nobreakspace 24.4.16\null \nobreakspace\textup{{\textup  {(i)}}\null }} gives
  \[
    d^K_{\mathrm{out}}\bigl(\phi_-^{(\alpha)}(y,r),b\bigr)=d^K_{\mathrm{in}}\bigl(\phi_-^{(\alpha)}(y,r),b\bigr)=d^K_{\mathrm{in}}\bigl(\phi_-^{(\alpha)}(y,r'),b\bigr).
  \]
  For the second equality, $r=r'$ if $r\leq R\lambda^K$, and otherwise both sides equal $d^{K+1}_{\mathrm{in}}(y,b)$ by \lk{section*.2840}{Lemma\nobreakspace 24.4.16\null \nobreakspace\textup{{\textup  {(iii)}}\null }}.
  Since $R\lambda^{K+1}(1+\tfrac12\eta)<R\lambda^K(1+\tfrac34\eta)$ (\lk{section*.2819}{Lemma\nobreakspace 24.4.10\null \nobreakspace\textup{{\textup  {(iii)}}\null }}), this shows that~\lk{section*.2836}{\textup{{\textup  {(3)}}\null }\nobreakspace \textup{{\textup  {(d)}}\null }} agrees with~\lk{section*.2837}{\textup{{\textup  {(3)}}\null }\nobreakspace \textup{{\textup  {(e)}}\null }} and that $d$ is given by the formula~\lk{section*.2837}{\textup{{\textup  {(3)}}\null }\nobreakspace \textup{{\textup  {(e)}}\null }} on all of $F_K\cap\{\norm{y}_\infty\geq a_K(w)+h_K\}$, which is the display of~\lk{section*.2846}{\textup{{\textup  {(iv)}}\null }}.
  \item \emph{Across $w=2^{-K-1}$.}
  Put $D=(\tfrac78 2^{-K-1},\tfrac{9}{16}2^{-K})$.
  Then $L|_D=\lambda^{K+1}$ (\lk{section*.2818}{Lemma\nobreakspace 24.4.10\null \nobreakspace\textup{{\textup  {(ii)}}\null }}), so the radii $a_m(w)$ for $0\leq m\leq K$ are constant on $D$ and common to both sides; moreover $r_K|_{D\cap I_K}=\infty$ and $r_{K+1}|_{D\cap I_{K+1}}=0$ (\lk{section*.2817}{Lemma\nobreakspace 24.4.10\null \nobreakspace\textup{{\textup  {(i)}}\null }}).
  Up to $\norm{y}_\infty=a_K(w)+h_K$, the formulas on the two sides of $2^{-K-1}$ coincide: on $S_{K,K}$ we have $0\leq\tfrac{16}{\alpha\eta}(\norm{y}_\infty-a_K(w))\leq R\lambda^K$, so the cap $r_K=\infty$ leaves the radius of the formula for $S_{K+1,K}$ unchanged.
  Beyond $a_K(w)+h_K$, the side of $K$ gives $d^K_{\mathrm{out}}(\lambda^{-1}y,b)=d^{K+1}_{\mathrm{out}}(y,b)$ by case~\textup{(3)}, since $\phi_-^{(\alpha)}(y,\infty)=\lambda^{-1}y$.
  The side of $K+1$ has $\rho_{K+1}=0$, so it gives $d^{K+1}_{\mathrm{in}}$ up to $R\lambda^{K+2}(1+\tfrac12\eta)$ and $d^{K+1}_{\mathrm{out}}$ beyond.
  Since $R\lambda^{K+2}(1+\tfrac12\eta)<R\lambda^{K+1}(1+\tfrac34\eta)$, both sides agree by \lk{section*.2838}{Lemma\nobreakspace 24.4.16\null \nobreakspace\textup{{\textup  {(i)}}\null }}.
  \item \emph{Across $w=\tfrac{15}{16}$.}
  For $w\in[\tfrac78,1]$ we have $r_0(w)=0$ and $u_0(w)=0$ (\lk{section*.2817}{Lemma\nobreakspace 24.4.10\null \nobreakspace\textup{{\textup  {(i)}}\null }}), so $L(w)=1$.
  Hence every formula over $[\tfrac78,\tfrac{15}{16}]$ gives $d^0_{\mathrm{in}}$ on $\{\norm{y}_\infty<a_0(w)+h_0\}$ and $d^0_{\mathrm{out}}$ elsewhere, by case~\textup{(3)}.
  Since $a_0(w)+h_0<R(1+\tfrac34\eta)$ (\lk{section*.2819}{Lemma\nobreakspace 24.4.10\null \nobreakspace\textup{{\textup  {(iii)}}\null }}), \lk{section*.2838}{Lemma\nobreakspace 24.4.16\null \nobreakspace\textup{{\textup  {(i)}}\null }} shows that all formulas over $[\tfrac78,1]$ give $d^0_{\mathrm{out}}$.
\end{enumerate}
The restriction in~\lk{section*.2846}{\textup{{\textup  {(iv)}}\null }} follows by \lk{section*.2826}{Lemma\nobreakspace 24.4.13\null \nobreakspace\textup{{\textup  {(iii)}}\null }} and \lk{section*.1381}{Lemma\nobreakspace 13.3.3\null \nobreakspace\textup{{\textup  {(i)}}\null }}, as $\lambda^K\cdot E_{\mathrm{out}}$ is the pullback of $E_{\mathrm{out}}$ along $(z,b)\mapsto(\lambda^{-K}z,b)$ (\lk{notation.24.4.4}{Notation\nobreakspace 24.4.4\null }).

\emph{Assertions~\lk{section*.2844}{\textup{{\textup  {(ii)}}\null }} and~\lk{section*.2845}{\textup{{\textup  {(iii)}}\null }}.}
By~\lk{section*.2843}{\textup{{\textup  {(i)}}\null }} and \lk{section*.2831}{Construction\nobreakspace 24.4.14\null \nobreakspace\textup{{\textup  {(2)}}\null }}, $d=d^0_{\mathrm{in}}=d_{E_{\mathrm{in}}}$ on $F_{\mathrm{core}}$, which contains $D_{R(1+\frac14\eta)}\times(U_{\mathrm{in}}\cap\{w\leq\tfrac{15}{16}\})$ and $\R^n\times(U_{\mathrm{in}}\cap\{w=0\})$ because $a_0(w)\geq R(1+\tfrac14\eta)$ (\lk{section*.2819}{Lemma\nobreakspace 24.4.10\null \nobreakspace\textup{{\textup  {(iii)}}\null }}).
By case~\textup{(5)} and \lk{section*.2830}{Construction\nobreakspace 24.4.14\null \nobreakspace\textup{{\textup  {(1)}}\null }}, $d=d_{E_{\mathrm{out}}}$ on $\R^n\times\{w\geq\tfrac78\}$.
The equalities of partitions follow by \lk{section*.2826}{Lemma\nobreakspace 24.4.13\null \nobreakspace\textup{{\textup  {(iii)}}\null }}.
\end{proof}

\begin{lemma}[The shell zoom commutes with base change]
\label{lem:gnerve-shell-zoom-base-change}
Let $(w,U_{\mathrm{in}},E_{\mathrm{in}},E_{\mathrm{out}})$ be shell-zoom data on $B_0=\DSt{k}\times P$ with constants $(R,\eta,\Lambda_{\mathrm{in}},\Lambda_{\mathrm{out}})$, let $\mathcal Z$ be its shell zoom (\lk{construction.24.4.14}{Construction\nobreakspace 24.4.14\null }), and let $f\colon P'\to P$ be a PL map of parameter polytopes.
Put $g=\id_{\DSt{k}}\times f$, and write $g^*$ for the component pullback along $\id_{\R^n}\times g$ (\lk{definition.13.2.9}{Definition\nobreakspace 13.2.9\null }).
Then $(w\circ g,g^{-1}U_{\mathrm{in}},g^*E_{\mathrm{in}},g^*E_{\mathrm{out}})$ is shell-zoom data on $\DSt{k}\times P'$ with the same constants, and its shell zoom is $g^*\mathcal Z$.
\end{lemma}
\begin{proof}[prf:gnerve-shell-zoom-base-change]
Put $G=\id_{\R^n}\times g$, $w'=w\circ g$, and $U'_{\mathrm{in}}=g^{-1}(U_{\mathrm{in}})$.

\emph{Step~1: the new tuple is shell-zoom data.}
The map $w'$ is PL, and the open set $U'_{\mathrm{in}}$ contains $\{0<w'\leq\tfrac{15}{16}\}=g^{-1}(\{0<w\leq\tfrac{15}{16}\})$.
By \lk{section*.2828}{Lemma\nobreakspace 24.4.13\null \nobreakspace\textup{{\textup  {(v)}}\null }}, $g^*E_{\mathrm{in}}$ and $g^*E_{\mathrm{out}}$ are $\Lambda_{\mathrm{in}}$- and $\Lambda_{\mathrm{out}}$-tame flagged-stratified families on $\R^n\times U'_{\mathrm{in}}$ and $\R^n\times\{w'>0\}$, with the finite polyhedral fibres of $E_{\mathrm{in}}$ and $E_{\mathrm{out}}$.
The partition $g^*E_{\mathrm{in}}$ satisfies the clamp condition by \lk{section*.2801}{Lemma\nobreakspace 24.4.5\null \nobreakspace\textup{{\textup  {(iv)}}\null }}.
Since $G$ maps $D_{R(1+\frac34\eta)}\times(U'_{\mathrm{in}}\cap\{w'>0\})$ into $D_{R(1+\frac34\eta)}\times(U_{\mathrm{in}}\cap\{w>0\})$, where $E_{\mathrm{out}}=E_{\mathrm{in}}$, \lk{section*.1381}{Lemma\nobreakspace 13.3.3\null \nobreakspace\textup{{\textup  {(i)}}\null }} gives $g^*E_{\mathrm{out}}=g^*E_{\mathrm{in}}$ on the former set.

\emph{Step~2: the new shell zoom.}
Every piece and every formula of \lk{construction.24.4.14}{Construction\nobreakspace 24.4.14\null } depends on $b$ only through $w(b)$, and $G$ fixes $y$.
Hence the new domain and pieces are the inverse images under $G$ of the old ones.
Since $d_{g^*E}=d_E\circ G$ for $E\in\{E_{\mathrm{in}},E_{\mathrm{out}}\}$ (\lk{section*.2828}{Lemma\nobreakspace 24.4.13\null \nobreakspace\textup{{\textup  {(v)}}\null }}), every formula for the new label map is the corresponding formula for $d$ composed with $G$, so the new label map is $d\circ G$.
By \lk{section*.2824}{Lemma\nobreakspace 24.4.13\null \nobreakspace\textup{{\textup  {(i)}}\null }}, its component partition is $g^*\mathcal Z$.
\end{proof}

\begin{lemma}[Shell charts trivialize the shell zoom near each shell]
\label{lem:gnerve-shell-chart}
Let $(w,U_{\mathrm{in}},E_{\mathrm{in}},E_{\mathrm{out}})$ be shell-zoom data, let $d$ and $\mathcal Z$ be the label map and the shell zoom of \lk{construction.24.4.14}{Construction\nobreakspace 24.4.14\null }, let $K\geq0$ and $0\leq m\leq K$, and write $\rho=\rho_{K,m}$ and $H_J=H_J^{K,m}$ (\lk{construction.24.4.15}{Construction\nobreakspace 24.4.15\null }).
\begin{enumerate}[label=\textup{(\roman*)}]
  \item\ilb{item:gnerve-shell-chart-inverse}
    The map $H_J$ is a PL homeomorphism of $\R^n\times B_0$ over $B_0$, with inverse $(z,b)\mapsto(y,b)$, where
    \[
      y_j=z_j\quad(j\in J),
      \qquad
      y_i=\phi_+^{(\alpha)}\bigl(z_i,\,\rho(\norm{z_J}_\infty,\pi_K(w(b)))\bigr)\quad(i\notin J).
    \]
  \item\ilb{item:gnerve-shell-chart-partition-coordinates}
    On $A_{K,m}^J$ we have $d=d^m_{\mathrm{in}}\circ H_J$; hence $\mathcal Z$ and $H_J^*(\lambda^m\cdot E_{\mathrm{in}})$ have the same restriction to $A_{K,m}^J$.
  \item\ilb{item:gnerve-shell-chart-charts-cover-transition-region}
    Let $(y_0,b_0)\in S_{K,m}$ and $J_0=\{j:\abs{y_{0,j}}>R\lambda^{m+1}\}$.
    Then $J_0\neq\varnothing$, the set $A_{K,m}^{J_0}$ is a neighbourhood of $(y_0,b_0)$ in $\R^n\times w^{-1}(I_K\cap(0,\tfrac{15}{16}])$, and $d=d^m_{\mathrm{in}}\circ H_{J_0}$ on a neighbourhood of $(y_0,b_0)$ in $\Omega$.
  \item\ilb{item:gnerve-shell-chart-codimension-bounds-coordinates}
    If moreover the second entry $a$ of $d(y_0,b_0)$ satisfies $a\leq n-q$ for some $1\leq q\leq n$, then $q<n$, $J_0\subseteq\{q+1,\ldots,n\}$, and
    \[
      \norm{(y_0)_{\leq q}}_\infty\leq R\lambda^{m+1}<a_m(w(b_0))\leq\norm{y_0}_\infty=\norm{(y_0)_{>q}}_\infty.
    \]
\end{enumerate}
\end{lemma}
\begin{proof}[prf:gnerve-shell-chart]
\emph{Assertion~\lk{section*.2849}{\textup{{\textup  {(i)}}\null }}.}
The radius $a_m$ is PL on $I_K$ (\lk{construction.24.4.8}{Construction\nobreakspace 24.4.8\null }, \lk{section*.2818}{Lemma\nobreakspace 24.4.10\null \nobreakspace\textup{{\textup  {(ii)}}\null }}), and so is $\min\{r_K,R\lambda^K\}$, since only finitely many affine pieces of $r_{\mathrm{std}}$ take values below $R\lambda^K$ (\lk{section*.2807}{Construction\nobreakspace 24.4.8\null \nobreakspace\textup{{\textup  {(1)}}\null }\nobreakspace\textup{{\textup  {(b)}}\null }}).
Hence $(y,b)\mapsto\rho(\norm{y_J}_\infty,\pi_K(w(b)))$ is PL, and so are $H_J$ and the displayed map (\lk{construction.24.4.7}{Construction\nobreakspace 24.4.7\null }, \lk{section*.1241}{Lemma\nobreakspace 11.1.13\null \nobreakspace\textup{{\textup  {(ii)}}\null }}).
Both maps fix $b$ and $y_J$, hence this radius, and at a fixed radius they are mutually inverse by \lk{section*.2810}{Lemma\nobreakspace 24.4.9\null \nobreakspace\textup{{\textup  {(i)}}\null }}.

\emph{Assertion~\lk{section*.2850}{\textup{{\textup  {(ii)}}\null }}.}
On $A_{K,m}$ we have $\pi_K(w)=w$, and we first show
\[
  d(y,b)=d^m_{\mathrm{in}}\bigl(\phi_-^{(\alpha)}(y,\rho(\norm{y}_\infty,w)),\,b\bigr).
\]
On $S_{K,m}$, this is \lk{section*.2833}{Construction\nobreakspace 24.4.14\null \nobreakspace\textup{{\textup  {(3)}}\null }\nobreakspace\textup{{\textup  {(a)}}\null }} ($m<K$) or \lk{section*.2835}{Construction\nobreakspace 24.4.14\null \nobreakspace\textup{{\textup  {(3)}}\null }\nobreakspace\textup{{\textup  {(c)}}\null }} ($m=K$).
Below $S_{K,m}$, we have $\rho=0$, and $d=d^m_{\mathrm{in}}$ there by \lk{section*.2831}{Construction\nobreakspace 24.4.14\null \nobreakspace\textup{{\textup  {(2)}}\null }} if $m=0$ and by \lk{section*.2834}{Construction\nobreakspace 24.4.14\null \nobreakspace\textup{{\textup  {(3)}}\null }\nobreakspace\textup{{\textup  {(b)}}\null }} if $m\geq1$.
Above $S_{K,m}$, if $m<K$, then $\rho=R\lambda^m$, and $d=d^{m+1}_{\mathrm{in}}$ agrees with the display by \lk{section*.2840}{Lemma\nobreakspace 24.4.16\null \nobreakspace\textup{{\textup  {(iii)}}\null }}.
If $m=K$, then $\rho_K=\min\{r_K(w),R\lambda^K\}$ there, and the display is \lk{section*.2836}{Construction\nobreakspace 24.4.14\null \nobreakspace\textup{{\textup  {(3)}}\null }\nobreakspace\textup{{\textup  {(d)}}\null }}.

Now let $(y,b)\in A_{K,m}^J$ and put $r=\rho(\norm{y}_\infty,w(b))=\rho(\norm{y_J}_\infty,w(b))$.
The points $\phi_-^{(\alpha)}(y,r)$ and $\pr_{\R^n}H_J(y,b)$ have the same coordinates $i\notin J$, and in each coordinate $j\in J$ they are $\phi_-^{(\alpha)}(y_j,r)$ and $y_j$.
Since $r\leq R\lambda^m$ and $\abs{y_j}>R\lambda^{m+1}$, both have the sign of $y_j$ and modulus greater than $R\lambda^m$ (\lk{section*.2811}{Lemma\nobreakspace 24.4.9\null \nobreakspace\textup{{\textup  {(ii)}}\null }}).
Hence the two points have the same clamp to $D_{R\lambda^m}$, and \lk{section*.2839}{Lemma\nobreakspace 24.4.16\null \nobreakspace\textup{{\textup  {(ii)}}\null }} gives $d=d^m_{\mathrm{in}}\circ H_J$ on $A_{K,m}^J$.
The second claim follows by \lk{section*.2826}{Lemma\nobreakspace 24.4.13\null \nobreakspace\textup{{\textup  {(iii)}}\null }} and \lk{section*.1381}{Lemma\nobreakspace 13.3.3\null \nobreakspace\textup{{\textup  {(i)}}\null }}, since $\lambda^m\cdot E_{\mathrm{in}}$ is the pullback of $E_{\mathrm{in}}$ along $(z,b)\mapsto(\lambda^{-m}z,b)$ (\lk{notation.24.4.4}{Notation\nobreakspace 24.4.4\null }).

\emph{Assertion~\lk{section*.2851}{\textup{{\textup  {(iii)}}\null }}.}
Put $e_0=(y_0,b_0)$.
Since $\norm{y_0}_\infty\geq a_m(w(b_0))>R\lambda^{m+1}$ (\lk{section*.2819}{Lemma\nobreakspace 24.4.10\null \nobreakspace\textup{{\textup  {(iii)}}\null }}), $J_0$ contains every index $j$ with $\abs{y_{0,j}}=\norm{y_0}_\infty$, so $J_0\neq\varnothing$ and $\abs{y_{0,i}}\leq R\lambda^{m+1}<\norm{y_0}_\infty$ for $i\notin J_0$.
These strict inequalities, the inequalities $\abs{y_{0,j}}>R\lambda^{m+1}$ for $j\in J_0$, and $a_m^-<a_m\leq a_m+h_m<a_m^+$ (\lk{section*.2819}{Lemma\nobreakspace 24.4.10\null \nobreakspace\textup{{\textup  {(iii)}}\null }}) persist near $e_0$, which proves the second claim.
If $w(b_0)$ is an interior point of $I_K\cap(0,\tfrac{15}{16}]$, then $A_{K,m}^{J_0}$ is a neighbourhood of $e_0$ in $\Omega$, and~\lk{section*.2850}{\textup{{\textup  {(ii)}}\null }} gives the third claim.
For the endpoints, put $D_K=(\tfrac78 2^{-K-1},\tfrac{9}{16}2^{-K})$ for $K\geq0$; then $L|_{D_K}=\lambda^{K+1}$, $r_K|_{D_K\cap I_K}=\infty$, and $r_{K+1}|_{D_K\cap I_{K+1}}=0$ (\lk{lemma.24.4.10}{Lemma\nobreakspace 24.4.10\null }\lk{section*.2817}{\textup{{\textup  {(i)}}\null }}--\lk{section*.2818}{\textup{{\textup  {(ii)}}\null }}).
\begin{enumerate}[label=\textup{(\arabic*)}]
  \item \emph{$w(b_0)=2^{-K-1}$.}
  On $\R^n\times w^{-1}(D_K)$ we have $H_{J_0}^{K,m}=H_{J_0}^{K+1,m}$: the radii $a_m$ are constant on $D_K$, and for $m=K$ the cap $r_K(\pi_K(w))=\infty$ of $\rho_{K,K}$ is inactive.
  Moreover $e_0\in S_{K+1,m}$, with the same set $J_0$.
  Hence~\lk{section*.2850}{\textup{{\textup  {(ii)}}\null }} and the second claim for $(K,m)$ and for $(K+1,m)$ give $d=d^m_{\mathrm{in}}\circ H_{J_0}$ on a neighbourhood of $e_0$ in $\R^n\times w^{-1}(D_K)$, which is open in $\Omega$.
  \item \emph{$K\geq1$, $w(b_0)=2^{-K}$ and $m<K$.}
  By the argument of case~\textup{(1)} for $K-1$, $H_{J_0}^{K,m}=H_{J_0}^{K-1,m}$ on $\R^n\times w^{-1}(D_{K-1})$, and $e_0\in S_{K-1,m}$ with the same set $J_0$, so case~\textup{(1)} for $(K-1,m)$ applies.
  \item \emph{$K\geq1$, $w(b_0)=2^{-K}$ and $m=K$.}
  On $w^{-1}(D_{K-1})$ we have $r_K(\pi_K(w))=0$, so $H_{J_0}=\id$ there.
  On the side of $I_K$, \lk{section*.2850}{\textup{{\textup  {(ii)}}\null }} gives $d=d^K_{\mathrm{in}}$ near $e_0$.
  At $w=2^{-K}$, where $L=\lambda^K$, \lk{section*.2819}{Lemma\nobreakspace 24.4.10\null \nobreakspace\textup{{\textup  {(iii)}}\null }}, \lk{section*.2809}{Construction\nobreakspace 24.4.8\null \nobreakspace\textup{{\textup  {(3)}}\null }}, and \lk{convention.24.4.6}{Convention\nobreakspace 24.4.6\null } give
  \[
    a_{K-1}(w)+h_{K-1}<a_K(w)\leq\norm{y_0}_\infty\leq a_K(w)+h_K=R\lambda^K\Bigl(1+\frac{3\eta}{8}+\frac{\eta^2}{256}\Bigr)-\frac{\eta R}{8}<R\lambda^K\Bigl(1+\frac{\eta}{2}\Bigr).
  \]
  Hence \lk{section*.2836}{Construction\nobreakspace 24.4.14\null \nobreakspace\textup{{\textup  {(3)}}\null }\nobreakspace\textup{{\textup  {(d)}}\null }} for $K-1$ applies near $e_0$ on the side of $I_{K-1}$, with
  \[
    \min\{r_{K-1}(w),R\lambda^{K-1}\}=R\lambda^{K-1}.
  \]
  There \lk{section*.2840}{Lemma\nobreakspace 24.4.16\null \nobreakspace\textup{{\textup  {(iii)}}\null }} gives $d=d^K_{\mathrm{in}}$ as well.
  Thus $d=d^K_{\mathrm{in}}\circ H_{J_0}$ on a neighbourhood of $e_0$ in $\R^n\times w^{-1}(D_{K-1})$.
  \item \emph{$K=m=0$ and $w(b_0)=\tfrac{15}{16}$.}
  Near $b_0$ we have $\pi_0(w)\geq\tfrac78$, hence $r_0(\pi_0(w))=0$ and $H_{J_0}=\id$.
  For $w\leq\tfrac{15}{16}$, \lk{section*.2850}{\textup{{\textup  {(ii)}}\null }} gives $d=d^0_{\mathrm{in}}$ near $e_0$.
  For $w\geq\tfrac{15}{16}$, \lk{section*.2830}{Construction\nobreakspace 24.4.14\null \nobreakspace\textup{{\textup  {(1)}}\null }} gives $d=d^0_{\mathrm{out}}$; since $\norm{y_0}_\infty\leq a_0+h_0<R(1+\tfrac34\eta)$ (\lk{section*.2819}{Lemma\nobreakspace 24.4.10\null \nobreakspace\textup{{\textup  {(iii)}}\null }}) and $U_{\mathrm{in}}$ is an open neighbourhood of $b_0$, \lk{section*.2838}{Lemma\nobreakspace 24.4.16\null \nobreakspace\textup{{\textup  {(i)}}\null }} gives $d^0_{\mathrm{out}}=d^0_{\mathrm{in}}$ near $e_0$.
  Thus $d=d^0_{\mathrm{in}}\circ H_{J_0}$ on a neighbourhood of $e_0$ in $\Omega$.
\end{enumerate}

\emph{Assertion~\lk{section*.2852}{\textup{{\textup  {(iv)}}\null }}.}
Put $(z_0,b_0)=H_{J_0}(y_0,b_0)$.
By~\lk{section*.2850}{\textup{{\textup  {(ii)}}\null }}, $a$ is the second entry of $d^m_{\mathrm{in}}(z_0,b_0)$, so \lk{section*.2841}{Lemma\nobreakspace 24.4.16\null \nobreakspace\textup{{\textup  {(iv)}}\null }} gives $\abs{z_{0,i}}\leq R\lambda^m$ for $i\leq n-a$, in particular for $i\leq q$.
For $j\in J_0$, however, $\abs{z_{0,j}}=\abs{y_{0,j}}>R\lambda^{m+1}$.
Hence $J_0\subseteq\{q+1,\ldots,n\}$, and $q<n$ because $J_0\neq\varnothing$.
By the definition of $J_0$, $\norm{(y_0)_{\leq q}}_\infty\leq R\lambda^{m+1}$, and $R\lambda^{m+1}<a_m(w(b_0))\leq\norm{y_0}_\infty$ by \lk{section*.2819}{Lemma\nobreakspace 24.4.10\null \nobreakspace\textup{{\textup  {(iii)}}\null }}.
Hence $\norm{y_0}_\infty=\norm{(y_0)_{>q}}_\infty$.
\end{proof}

\begin{lemma}[Triangulations of the shell zoom]
\label{lem:gnerve-shell-zoom-triangulation}
Let $(w,U_{\mathrm{in}},E_{\mathrm{in}},E_{\mathrm{out}})$ be shell-zoom data on $B_0$, and let $\mathcal Z$ be its shell zoom (\lk{construction.24.4.14}{Construction\nobreakspace 24.4.14\null }).
For every $K\geq0$, the piece $F_K$ carries a locally finite triangulation compatible with $\mathcal Z$.
The unions $F_{\mathrm{even}}$ and $F_{\mathrm{odd}}$ are disjoint unions of the pieces $F_K$ and closed subpolyhedra of $\Omega$, locally finite in $\R^n\times B_0$.
\end{lemma}
\begin{proof}[prf:gnerve-shell-zoom-triangulation]
Fix $K\geq0$ and $0\leq\ell\leq K$, and apply \lk{lemma.24.4.19}{Lemma\nobreakspace 24.4.19\null }\lk{section*.2849}{\textup{{\textup  {(i)}}\null }}--\lk{section*.2850}{\textup{{\textup  {(ii)}}\null }} to $(K,\ell)$.
The shell $S_{K,\ell}$ is compact.
Cut it into its $2n$ closed faces $S_{K,\ell}^{j,\pm}=S_{K,\ell}\cap\{\pm y_j=\norm{y}_\infty\}$.
On $S_{K,\ell}^{j,\pm}$ we have $\pm y_j=\norm{y}_\infty\geq a_\ell(w)>R\lambda^{\ell+1}$ (\lk{section*.2819}{Lemma\nobreakspace 24.4.10\null \nobreakspace\textup{{\textup  {(iii)}}\null }}), so $S_{K,\ell}^{j,\pm}\subseteq A_{K,\ell}^{\{j\}}$ (\lk{construction.24.4.15}{Construction\nobreakspace 24.4.15\null }), and $\mathcal Z=H_{\{j\}}^*(\lambda^\ell\cdot E_{\mathrm{in}})$ on $S_{K,\ell}^{j,\pm}$ for the PL homeomorphism $H_{\{j\}}=H_{\{j\}}^{K,\ell}$.
On the other pieces of $F_K$ in \lk{section*.2832}{Construction\nobreakspace 24.4.14\null \nobreakspace\textup{{\textup  {(3)}}\null }}, the restriction of $\mathcal Z$ is that of $\lambda^{\ell+1}\cdot E_{\mathrm{in}}$ or of a pullback of $\lambda^K\cdot E_{\mathrm{in}}$ or $\lambda^K\cdot E_{\mathrm{out}}$ along a PL homeomorphism $(y,b)\mapsto(\phi_-^{(\alpha)}(y,r),b)$ with $r\in\{\min\{r_K,R\lambda^K\},r_K\}$ (\lk{section*.2826}{Lemma\nobreakspace 24.4.13\null \nobreakspace\textup{{\textup  {(iii)}}\null }}, \lk{section*.2810}{Lemma\nobreakspace 24.4.9\null \nobreakspace\textup{{\textup  {(i)}}\null }}, \lk{section*.2815}{\textup{{\textup  {(vi)}}\null }}).
Hence every closed subpolyhedral piece of $F_K$ carries a compatible locally finite triangulation (\lk{proposition.A.11.13}{Proposition\nobreakspace A.11.13\null }), and these glue to a triangulation of $F_K$ by \lk{lemma.13.3.4}{Lemma\nobreakspace 13.3.4\null }.
Since $a_0(w)\to\infty$ as $w\to0^+$ (\lk{section*.2819}{Lemma\nobreakspace 24.4.10\null \nobreakspace\textup{{\textup  {(iii)}}\null }}), every compact subset of $\R^n\times B_0$ meets only finitely many $F_K$.
Finally, $F_{2m}\cap F_{2m'}=F_{2m+1}\cap F_{2m'+1}=\varnothing$ for $m\neq m'$ because $I_{2m}\cap I_{2m'}=I_{2m+1}\cap I_{2m'+1}=\varnothing$.
\end{proof}

\begin{proposition}[Tameness of the shell zoom]
\label{prop:gnerve-shell-zoom}
Let $(w,U_{\mathrm{in}},E_{\mathrm{in}},E_{\mathrm{out}})$ be shell-zoom data with constants $(R,\eta,\Lambda_{\mathrm{in}},\Lambda_{\mathrm{out}})$ (\lk{definition.24.4.11}{Definition\nobreakspace 24.4.11\null }), let $d$ and $\mathcal Z$ be its label map and shell zoom (\lk{construction.24.4.14}{Construction\nobreakspace 24.4.14\null }), and put
\[
  \Lambda_{\mathcal Z}=\max\Bigl\{\lambda\Lambda_{\mathrm{in}}\Bigl(1+\frac{16}{\eta}\Bigr)+\frac{16}{\eta},\ \lambda\Lambda_{\mathrm{out}}\Bigr\}.
\]
Then $\mathcal Z$ is a $\Lambda_{\mathcal Z}$-tame flagged-stratified family on $\Omega$ with finite polyhedral fibres, and its dimension label map is $d_{\mathcal Z}=d$ (\lk{notation.24.4.12}{Notation\nobreakspace 24.4.12\null }).
\end{proposition}
\begin{proof}[prf:gnerve-shell-zoom]
\emph{Step~1: local models.}
We show that every $e_0=(y_0,b_0)\in\Omega$ has an open neighbourhood $W\subseteq\Omega$, an input $E\in\{E_{\mathrm{in}},E_{\mathrm{out}}\}$, an integer $m\geq0$, and a PL homeomorphism $T$ over $B_0$ from $W$ onto an open subset of the domain of $E$ such that $d|_W=d_E\circ T$ and $T(y,b)=(\lambda^{-m}T_b(y),b)$, where
\begin{enumerate}[label=\textup{(\alph*)}]
  \item either $e_0\in S_{K,m}$, $E=E_{\mathrm{in}}$, and $T_b=\pr_{\R^n}H_{J_0}(-,b)$ for $J_0$ as in \lk{section*.2851}{Lemma\nobreakspace 24.4.19\null \nobreakspace\textup{{\textup  {(iii)}}\null }},
  \item or $T_b=\phi_-^{(\alpha)}(-,r(b))$ for a radius $r(b)\in[0,\infty]$ that does not depend on $y$.
\end{enumerate}
If $e_0$ lies on a shell, \lk{lemma.24.4.19}{Lemma\nobreakspace 24.4.19\null }\lk{section*.2849}{\textup{{\textup  {(i)}}\null }}--\lk{section*.2851}{\textup{{\textup  {(iii)}}\null }} gives a model of type~\textup{(a)}.
Otherwise one of the following cases applies, and $W$ can be chosen open in the indicated region.
\begin{enumerate}[label=\textup{(\arabic*)}]
  \item If $w(b_0)=0$, then $F_{\mathrm{core}}$ contains a neighbourhood of $e_0$ in $\Omega$, since $U_{\mathrm{in}}$ is open and $a_0(w)\to\infty$ as $w\to0^+$ (\lk{section*.2819}{Lemma\nobreakspace 24.4.10\null \nobreakspace\textup{{\textup  {(iii)}}\null }}); there $d=d_{E_{\mathrm{in}}}$ by \lk{section*.2844}{Lemma\nobreakspace 24.4.17\null \nobreakspace\textup{{\textup  {(ii)}}\null }}, and $T=\id$.
  \item If $w(b_0)>\tfrac78$, then $d=d_{E_{\mathrm{out}}}$ on $\{w>\tfrac78\}$ by \lk{section*.2845}{Lemma\nobreakspace 24.4.17\null \nobreakspace\textup{{\textup  {(iii)}}\null }}, and $T=\id$.
  \item If $0<w(b_0)\leq\tfrac78$ and $w(b_0)$ is an interior point of $I_K$, we work over the open set $w^{-1}(\operatorname{int}I_K\cap(0,\tfrac{15}{16}))$.
  On $\{\norm{y}_\infty<a_0(w)\}$, $d=d^0_{\mathrm{in}}$; on $\{a_m(w)+h_m<\norm{y}_\infty<a_{m+1}(w)\}$ for $m<K$, $d=d^{m+1}_{\mathrm{in}}$; and on $\{\norm{y}_\infty>a_K(w)+h_K\}$, $d=d^K_{\mathrm{out}}\circ\phi_-^{(\alpha)}(-,r_K(w))$ by \lk{section*.2846}{Lemma\nobreakspace 24.4.17\null \nobreakspace\textup{{\textup  {(iv)}}\null }}.
  The map $(y,b)\mapsto(\phi_-^{(\alpha)}(y,r_K(w(b))),b)$ is a PL homeomorphism of $\R^n\times w^{-1}(\operatorname{int}I_K)$ over $B_0$ by \lk{section*.2815}{Lemma\nobreakspace 24.4.9\null \nobreakspace\textup{{\textup  {(vi)}}\null }} and \lk{section*.1241}{Lemma\nobreakspace 11.1.13\null \nobreakspace\textup{{\textup  {(ii)}}\null }}.
  \item If $w(b_0)=2^{-K-1}$ for some $K\geq0$, we work over $w^{-1}(D)$ for $D=(\tfrac78 2^{-K-1},\tfrac{9}{16}2^{-K})$, where $L=\lambda^{K+1}$, $r_K|_{D\cap I_K}=\infty$, and $r_{K+1}|_{D\cap I_{K+1}}=0$ (\lk{lemma.24.4.10}{Lemma\nobreakspace 24.4.10\null }\lk{section*.2817}{\textup{{\textup  {(i)}}\null }}--\lk{section*.2818}{\textup{{\textup  {(ii)}}\null }}).
  The core and the regions between the shells $S_{K,m}$ and $S_{K,m+1}$ for $m<K$ are as in case~\textup{(3)} on both sides of $2^{-K-1}$.
  On $\{\norm{y}_\infty>a_K(w)+h_K\}$, $d=d^{K+1}_{\mathrm{out}}$: on the side of $I_K$ by \lk{section*.2846}{Lemma\nobreakspace 24.4.17\null \nobreakspace\textup{{\textup  {(iv)}}\null }} with $\phi_-^{(\alpha)}(y,\infty)=\lambda^{-1}y$, and on the side of $I_{K+1}$ because $\rho_{K+1}=0$ gives $d=d^{K+1}_{\mathrm{in}}$ for $\norm{y}_\infty\leq a_{K+1}(w)+h_{K+1}$, where $d^{K+1}_{\mathrm{in}}=d^{K+1}_{\mathrm{out}}$ by \lk{section*.2819}{Lemma\nobreakspace 24.4.10\null \nobreakspace\textup{{\textup  {(iii)}}\null }} and \lk{section*.2838}{Lemma\nobreakspace 24.4.16\null \nobreakspace\textup{{\textup  {(i)}}\null }}, and $d=d^{K+1}_{\mathrm{out}}$ beyond by \lk{section*.2846}{Lemma\nobreakspace 24.4.17\null \nobreakspace\textup{{\textup  {(iv)}}\null }}.
\end{enumerate}
The upper endpoint $2^{-K}$ of $I_K$ is the lower endpoint of $I_{K-1}$ if $K\geq1$, and $\tfrac{15}{16}>\tfrac78$, so the cases cover the complement of the shells.
Since $U_{\mathrm{in}}$ and $\{w>0\}$ are open, we may shrink $W$ so that $T(W)$ lies in the domain of $E$.
By \lk{section*.2826}{Lemma\nobreakspace 24.4.13\null \nobreakspace\textup{{\textup  {(iii)}}\null }}, $\mathcal Z|_W=(T|_W)^*E$.

\emph{Step~2: $\mathcal Z\in\PLStrat$.}
By \lk{lemma.24.4.20}{Lemma\nobreakspace 24.4.20\null }, the closed pieces $F_{\mathrm{even}}$ and $F_{\mathrm{odd}}$ carry locally finite triangulations compatible with $\mathcal Z$, and so do $F_{\mathrm{out},0}$ and $F_{\mathrm{core}}$, on which $\mathcal Z$ restricts to $E_{\mathrm{out}}$ and $E_{\mathrm{in}}$ (\lk{lemma.24.4.17}{Lemma\nobreakspace 24.4.17\null }\lk{section*.2844}{\textup{{\textup  {(ii)}}\null }}--\lk{section*.2845}{\textup{{\textup  {(iii)}}\null }}, \lk{proposition.A.11.13}{Proposition\nobreakspace A.11.13\null }).
By \lk{lemma.13.3.4}{Lemma\nobreakspace 13.3.4\null }, they glue to a locally finite triangulation of $\Omega$ compatible with $\mathcal Z$, hence with $d$, which is constant on the pieces of $\mathcal Z$.
Thus $(\Omega,d)$ is a labelled polyhedron with component partition $\mathcal Z$ (\lk{definition.11.2.6}{Definition\nobreakspace 11.2.6\null }).
Let $(W,E,T)$ be a local model at $e_0$.
By \lk{section*.2825}{Lemma\nobreakspace 24.4.13\null \nobreakspace\textup{{\textup  {(ii)}}\null }}, each stratum of $E$ is open and closed in its label locus, so the local components of the label loci of $d_E$ are the local components of the strata of $E$.
Hence a basic chart of $E|_{T(W)}$ at $T(e_0)$ (\lk{corollary.13.4.44}{Corollary\nobreakspace 13.4.44\null }, \lk{lemma.11.2.36}{Lemma\nobreakspace 11.2.36\null }, \lk{definition.11.2.26}{Definition\nobreakspace 11.2.26\null }) is a labelled basic chart of $(T(W),d_E)$, and its composite with $T$ is a labelled basic chart of $(\Omega,d)$ at $e_0$ (\lk{definition.11.3.7}{Definition\nobreakspace 11.3.7\null }).
By \lk{lemma.11.3.11}{Lemma\nobreakspace 11.3.11\null }, $\mathcal Z\in\PLStrat$ with the frontier order.
Since the first entry of $d$ is the row, $\mathcal Z$ is a substratification of $(\R^n\times B_0)|_\Omega$ (\lk{definition.13.2.11}{Definition\nobreakspace 13.2.11\null }).
Moreover, for $e\in W$, the component through $e$ of the intersection of $W$ with its stratum is carried by $T$ onto the component through $T(e)$ of the intersection of $T(W)$ with the stratum of $E$.
Both are open in their strata, which are PL manifolds of pure dimension (\lk{section*.1296}{Proposition\nobreakspace 11.2.31\null \nobreakspace\textup{{\textup  {(i)}}\null }}), and $T$ is a PL homeomorphism over $B_0$.
Hence the stratum of $\mathcal Z$ through $e$ has the row and the relative spatial dimension recorded in $d_E(T(e))=d(e)$.

\emph{Step~3: row charts with slopes at most $\Lambda_{\mathcal Z}$.}
Fix $e_0=(y_0,b_0)$ with $d(e_0)=(j,a)$ over the row $S$, put $q=n-a$, and let $(W,E,T)$ be a local model at $e_0$.
If $q\geq1$ and the model is of type~\textup{(a)}, then \lk{section*.2852}{Lemma\nobreakspace 24.4.19\null \nobreakspace\textup{{\textup  {(iv)}}\null }} gives $J_0\subseteq\{q+1,\ldots,n\}$, so the radius of $H_{J_0}$ depends only on $(y_{>q},b)$; in a model of type~\textup{(b)} the radius depends only on $b$; and if $q=0$, then $y_{>q}=y$.
In all cases, $T$ is the restriction of a PL homeomorphism over $B_0$ of $\R^n\times B_T$ for an open set $B_T\subseteq B_0$, and each coordinate of $T_b(y)$ and of $T_b^{-1}(z)$ depends only on the same coordinate and on the radius (\lk{section*.2849}{Lemma\nobreakspace 24.4.19\null \nobreakspace\textup{{\textup  {(i)}}\null }}, \lk{section*.2810}{Lemma\nobreakspace 24.4.9\null \nobreakspace\textup{{\textup  {(i)}}\null }}).
Hence $T$ and $T^{-1}$ induce mutually inverse PL homeomorphisms $\overline T$ and $\overline T^{-1}$ of $\R^a\times(S\cap B_T)$ over $S$, with $(\last_a,\pr_S)\circ T=\overline T\circ(\last_a,\pr_S)$ on $W\cap(\R^n\times S)$.
Let $\varphi\colon V\times\Cone(L)\xrightarrow{\cong}W_E$ be a row chart of $E_S$ at $T(e_0)$ with slopes at most $\Lambda_E\in\{\Lambda_{\mathrm{in}},\Lambda_{\mathrm{out}}\}$; it has spatial dimension $a$ by \lk{lemma.13.2.17}{Lemma\nobreakspace 13.2.17\null }.
Since $V$ is locally connected and $L$ is compact, there are a connected relatively open neighbourhood $V'\subseteq V$ of $\varphi^{-1}(T(e_0))$ and $\varepsilon>0$ with $\varphi(V'\times\Cone_{<\varepsilon}(L))\subseteq T(W)$.
Let $\operatorname{sh}_\varepsilon\colon\Cone(L)\xrightarrow{\cong}\Cone_{<\varepsilon}(L)$ be the cone shrinking of \lk{lemma.11.2.24}{Lemma\nobreakspace 11.2.24\null } for a finite triangulation of $L$ compatible with its strata (\lk{lemma.11.5.3}{Lemma\nobreakspace 11.5.3\null }), and put
\[
  \psi\colon\overline T^{-1}(V')\times\Cone(L)\longrightarrow\Omega,
  \qquad
  \psi\bigl((v,b),c\bigr)=T^{-1}\bigl(\varphi(\overline T(v,b),\operatorname{sh}_\varepsilon(c))\bigr).
\]
The pieces of $E_S$ on the image of $\varphi$ restricted to $V'\times\Cone_{<\varepsilon}(L)$ are the connected sets $\varphi(V'\times\sigma)$ for the strata $\sigma$ of $\Cone_{<\varepsilon}(L)$ (\lk{definition.11.2.44}{Definition\nobreakspace 11.2.44\null }, \lk{section*.1381}{Lemma\nobreakspace 13.3.3\null \nobreakspace\textup{{\textup  {(i)}}\null }}), and $T^{-1}$ carries them onto the pieces of $\mathcal Z_S$ on the image of $\psi$ by Step~1.
Hence $\psi$ is a cone chart, and $(\last_a,\pr_S)\circ\psi$ is the projection to $\overline T^{-1}(V')$.
Every piece $\varphi(V'\times\sigma)$ with $\sigma\neq\{0\}$ has dimension greater than $\dim V'$, so its label differs from $(j,a)$ (\lk{section*.1296}{Proposition\nobreakspace 11.2.31\null \nobreakspace\textup{{\textup  {(i)}}\null }}).
Hence the zero section of $\psi$ is the intersection of the image of $\psi$ with $d^{-1}(j,a)$; being connected and containing $e_0$, it is the intersection of the image with the stratum of $e_0$, and $\psi$ is a row chart (\lk{definition.13.2.16}{Definition\nobreakspace 13.2.16\null }).
By Step~2 and \lk{corollary.13.4.44}{Corollary\nobreakspace 13.4.44\null }, $\mathcal Z$ is a flagged-stratified family on $\Omega$, and by Step~2 its dimension label map is $d$.

To bound the slopes, let $q\geq1$, as there is nothing to bound for $q=0$, fix $b$ and $c\in\Cone(L)$, let $y,y'$ lie on the leaf $\ell^\psi_{c,b}$ (\lk{definition.24.1.11}{Definition\nobreakspace 24.1.11\null }), and put $z=T_b(y)$, $z'=T_b(y')$, and $\Delta=\norm{y_{>q}-y'_{>q}}_\infty$.
The points $\lambda^{-m}z$ and $\lambda^{-m}z'$ lie on the leaf $\ell^\varphi_{\operatorname{sh}_\varepsilon(c),b}$, and the dilation cancels in the slope bound of $\varphi$:
\[
  \norm{z_{\leq q}-z'_{\leq q}}_\infty\leq\Lambda_E\norm{z_{>q}-z'_{>q}}_\infty.
\]
\begin{enumerate}[label=\textup{(\arabic*)}]
  \item In a model of type~\textup{(b)}, $\phi_-^{(\alpha)}(-,r(b))$ is $1$-Lipschitz with $\lambda$-Lipschitz inverse in each coordinate (\lk{section*.2812}{Lemma\nobreakspace 24.4.9\null \nobreakspace\textup{{\textup  {(iii)}}\null }}), so $\norm{y_{\leq q}-y'_{\leq q}}_\infty\leq\lambda\Lambda_E\Delta$.
  \item In a model of type~\textup{(a)}, put $r=\rho_{K,m}(\norm{y_{J_0}}_\infty,\pi_K(w(b)))$ and $r'=\rho_{K,m}(\norm{y'_{J_0}}_\infty,\pi_K(w(b)))$.
  Since $J_0\subseteq\{q+1,\ldots,n\}$ and $\rho_{K,m}$ is $\tfrac{16}{\alpha\eta}$-Lipschitz in its first argument, $\abs{r-r'}\leq\tfrac{16}{\alpha\eta}\Delta$, so \lk{section*.2812}{Lemma\nobreakspace 24.4.9\null \nobreakspace\textup{{\textup  {(iii)}}\null }} gives $\abs{z_\ell-z'_\ell}\leq(1+\tfrac{16}{\eta})\Delta$ for every $\ell>q$, both for $\ell\in J_0$ and for $\ell\notin J_0$.
  Since $y_{\leq q}=\phi_+^{(\alpha)}(z_{\leq q},r)$ and $y'_{\leq q}=\phi_+^{(\alpha)}(z'_{\leq q},r')$, \lk{section*.2812}{Lemma\nobreakspace 24.4.9\null \nobreakspace\textup{{\textup  {(iii)}}\null }} yields
  \[
    \norm{y_{\leq q}-y'_{\leq q}}_\infty
    \leq\lambda\norm{z_{\leq q}-z'_{\leq q}}_\infty+\alpha\abs{r-r'}
    \leq\Bigl(\lambda\Lambda_{\mathrm{in}}\Bigl(1+\frac{16}{\eta}\Bigr)+\frac{16}{\eta}\Bigr)\Delta,
  \]
  which depends on neither $m$ nor $K$.
\end{enumerate}
In both cases the slopes of $\psi$ are at most $\Lambda_{\mathcal Z}$.

\emph{Step~4: finite polyhedral fibres.}
By \lk{section*.1381}{Lemma\nobreakspace 13.3.3\null \nobreakspace\textup{{\textup  {(i)}}\null }} and \lk{section*.2824}{Lemma\nobreakspace 24.4.13\null \nobreakspace\textup{{\textup  {(i)}}\null }}, the fibre $\mathcal Z_b$ is the component partition of $d(-,b)$.
For $w(b)=0$ and for $w(b)\geq\tfrac{15}{16}$, it is the fibre of $E_{\mathrm{in}}$ or $E_{\mathrm{out}}$ by \lk{lemma.24.4.17}{Lemma\nobreakspace 24.4.17\null }\lk{section*.2844}{\textup{{\textup  {(ii)}}\null }}--\lk{section*.2845}{\textup{{\textup  {(iii)}}\null }}.
Let $w(b)\in I_K\cap(0,\tfrac{15}{16}]$.
The pieces of \lk{construction.24.4.14}{Construction\nobreakspace 24.4.14\null } at $b$ are cut out by finitely many affine inequalities in $y$, and on each of them the map $y\mapsto\lambda^{-m}\phi_-^{(\alpha)}(y,r)$ of its formula, with $r$ constant or a PL function of $\norm{y}_\infty$, is affine on each of finitely many regions cut out by affine inequalities (\lk{construction.24.4.7}{Construction\nobreakspace 24.4.7\null }).
Let $G$ be the hyperplane arrangement in $\R^n$ formed by the hyperplanes of all these inequalities and by the inverse images, under the affine extensions of the finitely many affine branches of these maps, of the hyperplanes of arrangements refining the fibres of $E_{\mathrm{in}}$ and $E_{\mathrm{out}}$ at $b$ (\lk{lemma.24.1.5}{Lemma\nobreakspace 24.1.5\null }, \lk{definition.24.1.3}{Definition\nobreakspace 24.1.3\null }).
Every face of $G$ lies in one piece, on which one branch maps it into one face of the input arrangement, hence into one piece of the input fibre.
Thus $d(-,b)$ is constant on every face of $G$, and since faces are connected, every piece of $\mathcal Z_b$ is a union of faces of $G$.
By \lk{lemma.24.1.5}{Lemma\nobreakspace 24.1.5\null }, $\mathcal Z_b$ is finite polyhedral.
\end{proof}

\begin{lemma}[Norm inequalities on the skeleta of the shell zoom]
\label{lem:gnerve-shell-zoom-skeleta}
Let $(w,U_{\mathrm{in}},E_{\mathrm{in}},E_{\mathrm{out}})$ be shell-zoom data with constants $(R,\eta,\Lambda_{\mathrm{in}},\Lambda_{\mathrm{out}})$ (\lk{definition.24.4.11}{Definition\nobreakspace 24.4.11\null }), and let $\mathcal Z$ be its shell zoom (\lk{construction.24.4.14}{Construction\nobreakspace 24.4.14\null }), a flagged-stratified family by \lk{proposition.24.4.21}{Proposition\nobreakspace 24.4.21\null }.
Let $1\leq q\leq n$, $K\geq0$, and $(y,b)\in\mathcal Z^{\leq n-q}$ with $w(b)\in I_K\cap(0,\tfrac{15}{16}]$.
\begin{enumerate}[label=\textup{(\roman*)}]
  \item\ilb{item:gnerve-shell-zoom-skeleta-head-tail-separation-inside-shells}
    If $a_0(w(b))\leq\norm{y}_\infty\leq R\lambda^{K+1}(1+\tfrac12\eta)$, then $\norm{y_{\leq q}}_\infty<\norm{y}_\infty=\norm{y_{>q}}_\infty$ and $\norm{y}_\infty\geq R\lambda^K(1+\tfrac14\eta)$.
  \item\ilb{item:gnerve-shell-zoom-skeleta-skeletal-control-outer-region}
    If $\norm{y}_\infty\geq R\lambda^{K+1}(1+\tfrac12\eta)$, then $z=\lambda^{-K}\phi_-^{(\alpha)}(y,r_K(w(b)))$ satisfies $(z,b)\in(E_{\mathrm{out}})^{\leq n-q}$, $\norm{z_{>q}}_\infty\leq\lambda^{-K}\norm{y_{>q}}_\infty$, and $\norm{z}_\infty\geq\lambda^{-K-1}\norm{y}_\infty\geq R(1+\tfrac12\eta)$.
\end{enumerate}
\end{lemma}
\begin{proof}[prf:gnerve-shell-zoom-skeleta]
Put $w=w(b)$.
By \lk{proposition.24.4.21}{Proposition\nobreakspace 24.4.21\null }, $d_{\mathcal Z}=d$, so the second entry of $d(y,b)$ is at most $n-q$.

\emph{Assertion~\lk{section*.2856}{\textup{{\textup  {(i)}}\null }}.}
Since $a_0(w)\geq R\lambda^K(1+\tfrac14\eta)$ (\lk{section*.2819}{Lemma\nobreakspace 24.4.10\null \nobreakspace\textup{{\textup  {(iii)}}\null }}), it remains to show $\norm{y_{\leq q}}_\infty<\norm{y}_\infty$, since then $\norm{y}_\infty=\norm{y_{>q}}_\infty$.
\begin{enumerate}[label=\textup{(\arabic*)}]
  \item If $(y,b)\in S_{K,m}$ for some $0\leq m\leq K$, this is \lk{section*.2852}{Lemma\nobreakspace 24.4.19\null \nobreakspace\textup{{\textup  {(iv)}}\null }}.
  \item If $a_m(w)+h_m\leq\norm{y}_\infty\leq a_{m+1}(w)$ for some $m<K$, then $d=d^{m+1}_{\mathrm{in}}$ there, so \lk{section*.2841}{Lemma\nobreakspace 24.4.16\null \nobreakspace\textup{{\textup  {(iv)}}\null }} gives $\norm{y_{\leq q}}_\infty\leq R\lambda^{m+1}<a_m(w)<\norm{y}_\infty$.
  \item If $a_K(w)+h_K\leq\norm{y}_\infty\leq R\lambda^{K+1}(1+\tfrac12\eta)$, then $d(y,b)=d^K_{\mathrm{in}}(\phi_-^{(\alpha)}(y,r),b)$ with $r=\min\{r_K(w),R\lambda^K\}$, so \lk{section*.2841}{Lemma\nobreakspace 24.4.16\null \nobreakspace\textup{{\textup  {(iv)}}\null }} gives $\norm{\phi_-^{(\alpha)}(y,r)_{\leq q}}_\infty\leq R\lambda^K$.
  Since $\abs{y_i-\phi_-^{(\alpha)}(y_i,r)}\leq\alpha r$ (\lk{construction.24.4.7}{Construction\nobreakspace 24.4.7\null }), we get $\norm{y_{\leq q}}_\infty\leq R\lambda^K+\alpha R\lambda^K=R\lambda^{K+1}<a_K(w)<\norm{y}_\infty$.
\end{enumerate}

\emph{Assertion~\lk{section*.2857}{\textup{{\textup  {(ii)}}\null }}.}
Put $r=r_K(w)$.
By \lk{section*.2846}{Lemma\nobreakspace 24.4.17\null \nobreakspace\textup{{\textup  {(iv)}}\null }}, $d(y,b)=d_{E_{\mathrm{out}}}(z,b)$, so $(z,b)\in(E_{\mathrm{out}})^{\leq n-q}$.
By \lk{section*.2811}{Lemma\nobreakspace 24.4.9\null \nobreakspace\textup{{\textup  {(ii)}}\null }}, $\lambda^{-1}\abs{y_i}\leq\abs{\phi_-^{(\alpha)}(y_i,r)}\leq\abs{y_i}$ for every $i$, which gives both bounds.
Finally, $\lambda^{-K-1}R\lambda^{K+1}(1+\tfrac12\eta)=R(1+\tfrac12\eta)$.
\end{proof}

Replacing the dyadic zoom of \lk{lemma.19.3.3}{Lemma\nobreakspace 19.3.3\null } by the shell zoom yields a tame collar ramp gluing $\Theta_{\mathrm{ramp}}^*\widehat A$ to a shell zoom with a uniform slope bound.

\begin{definition}[Tame ramp data]
\label{def:gnerve-tame-ramp-data}
Let $n\geq1$, $k\geq1$, $R>0$, $\eta_0\in(0,R/4)$, and $\Lambda\geq0$, let $P$ be a parameter polytope, and put $\eta=\min\{\tfrac{1}{16},\tfrac{\eta_0}{2R}\}\in(0,\tfrac18)$.
\emph{Tame ramp data} on $\DSt{k}\times P$ with constants $(R,\eta_0,\Lambda)$ are a tuple $(A,\mu,E_{\mathrm{out}})$ consisting of:
\begin{enumerate}[label=\textup{(\arabic*)}]
  \item\ilb{item:gnerve-tame-ramp-data-inner}
    a family $A\in\Norm_{n,k}(P)$ on $D_R$ such that $\widehat A=\operatorname{ext}(A)\in\Past(\FlagR{n}\times\DSt{k}\times P)$ (\lk{section*.2072}{Lemma\nobreakspace 17.1.14\null \nobreakspace\textup{{\textup  {(ii)}}\null }}) is invariant under translation in $x_i$ on $\{\epsilon x_i>R-\eta_0\}$ for every $1\leq i\leq n$ and every $\epsilon\in\{-1,1\}$, that is, $R-\eta_0$ is an end radius of $\widehat A$ (\lk{definition.13.6.2}{Definition\nobreakspace 13.6.2\null });
  \item\ilb{item:gnerve-tame-ramp-data-profile}
    a PL map $\mu\colon[0,1]\times P\to[0,1]$ satisfying $u\leq\mu(u,p)\leq1$ for all $(u,p)\in[0,1]\times P$;
  \item\ilb{item:gnerve-tame-ramp-data-outer}
    a family $E_{\mathrm{out}}$ satisfying one of the following two cases:
    \begin{enumerate}[label=\textup{(\alph*)}]
      \item\ilb{item:gnerve-tame-ramp-data-prescribed-directed-tail} $\mu\equiv1$, and $E_{\mathrm{out}}\in\Past_{\mathrm{tame},\Lambda}^+(\FlagR{n}\times\Delta_{\mathrm{st}}^{[1,k]}\times P)$ agrees with $\widehat A|_{\Delta^{[1,k]}\times P}$ on $D_{R(1+\frac34\eta)}\times\Delta^{[1,k]}\times P$;
      \item\ilb{item:gnerve-tame-ramp-data-full-directed-base} $E_{\mathrm{out}}\in\Past_{\mathrm{tame},\Lambda}^+(\FlagR{n}\times\DSt{k}\times P)$ agrees with $\widehat A$ on $D_{R(1+\frac34\eta)}\times\DSt{k}\times P$.
    \end{enumerate}
\end{enumerate}
\end{definition}

\begin{lemma}[Collars and Lipschitz bounds of tame ramp data]
\label{lem:gnerve-tame-ramp-collars}
Let $(A,\mu,E_{\mathrm{out}})$ be tame ramp data on $\DSt{k}\times P$ with constants $(R,\eta_0,\Lambda)$ (\lk{definition.24.4.23}{Definition\nobreakspace 24.4.23\null }).
Then $D_R$ is collared in $\widehat A$ with width $\eta_0$, hence has two-sided normal collar width $\eta_0$ in $\widehat A$ (\lk{definition.17.1.6}{Definition\nobreakspace 17.1.6\null }, \lk{lemma.17.1.10}{Lemma\nobreakspace 17.1.10\null }).
Moreover, there exist a joint Lipschitz constant $M_A\geq1$ of the finite polyhedral family $\widehat A$ and a constant $1\leq\Lambda_A\leq M_A$ such that $\widehat A\in\Past_{\mathrm{tame},\Lambda_A}^+(\FlagR{n}\times\DSt{k}\times P)$.
\end{lemma}
\begin{proof}[prf:gnerve-tame-ramp-collars]
By \lk{section*.2859}{Definition\nobreakspace 24.4.23\null \nobreakspace\textup{{\textup  {(1)}}\null }}, $\widehat A$ is invariant under translation in $x_i$ on $\{\epsilon x_i>R-\eta_0\}$ for every $i$ and every sign $\epsilon$, so $D_R$ is collared in $\widehat A$ with width $\eta_0$ (\lk{definition.17.1.6}{Definition\nobreakspace 17.1.6\null }) and therefore has two-sided normal collar width $\eta_0$ in $\widehat A$ (\lk{lemma.17.1.10}{Lemma\nobreakspace 17.1.10\null }).
By \lk{corollary.24.1.15}{Corollary\nobreakspace 24.1.15\null }, $\widehat A\in\Past_{\mathrm{tame}}^+(\FlagR{n}\times\DSt{k}\times P)$.
Since $\widehat A$ is finite polyhedral by \lk{proposition.24.1.10}{Proposition\nobreakspace 24.1.10\null }, \lk{proposition.24.1.14}{Proposition\nobreakspace 24.1.14\null } supplies a joint Lipschitz constant $M_A\geq1$ for its row charts.
Fixing the base point in the joint estimate bounds the slopes of these charts by $M_A$ (\lk{definition.24.1.12}{Definition\nobreakspace 24.1.12\null }), so $\Lambda_A=M_A$ will do.
\end{proof}

\begin{construction}[Tame collar ramp]
\label{con:gnerve-tame-ramp}
Let $(A,\mu,E_{\mathrm{out}})$ be tame ramp data on $\DSt{k}\times P$ with constants $(R,\eta_0,\Lambda)$ (\lk{definition.24.4.23}{Definition\nobreakspace 24.4.23\null }), put $\eta=\min\{\tfrac{1}{16},\tfrac{\eta_0}{2R}\}$, and use \lk{convention.24.4.6}{Convention\nobreakspace 24.4.6\null }--\lk{construction.24.4.8}{Construction\nobreakspace 24.4.8\null } for $(R,\eta)$.
Define
\[
  r_{\mathrm{ramp}}(w)=R\Bigl(1+\frac{\eta}{8}\Bigr)L(w),
  \qquad
  h_{\mathrm{ramp}}=\frac{\eta}{16}R,
  \qquad
  \chi_w(r)=\clamp_{[0,1]}\Bigl(\frac{r-r_{\mathrm{ramp}}(w)}{h_{\mathrm{ramp}}}\Bigr).
\]
Define the parameter map $\Theta$ (landing in $\Delta^{[1,k]}\times P$ in case~\lk{section*.2862}{Definition\nobreakspace 24.4.23\null \nobreakspace\textup{{\textup  {(3)}}\null }\nobreakspace\textup{{\textup  {(a)}}\null }} and in $\{T_1>0\}\times P\subseteq\DSt{k}\times P$ in case~\lk{section*.2863}{Definition\nobreakspace 24.4.23\null \nobreakspace\textup{{\textup  {(3)}}\null }\nobreakspace\textup{{\textup  {(b)}}\null }}) and the ramp map $\Theta_{\mathrm{ramp}}$ by
\begin{equations*}[rL]
  \Theta\colon\{T_1>0\}\times P&\longrightarrow\DSt{k}\times P,
  \qquad
  \Theta(T_1,T_{>1},p)=\bigl(\mu(T_1,p),\,T_{>1},\,p\bigr),\\
  \tau(r,t,p)&=\min\bigl\{\mu(T_1(t),p),\,T_1(t)+\chi_{T_1(t)}(r)\bigr\},\\
  \Theta_{\mathrm{ramp}}\colon\R^n\times\{T_1>0\}\times P&\longrightarrow\R^n\times\{T_1>0\}\times P,\\
  \Theta_{\mathrm{ramp}}(y,t,p)&=\bigl(y,\,(\tau(\norm{y}_\infty,t,p),T_{>1}),\,p\bigr).
\end{equations*}
We pull back $\widehat A$ along $\Theta$ regarded as a map to $\DSt{k}\times P$, and $E_{\mathrm{out}}$ along $\Theta$ regarded as a map to the base of $E_{\mathrm{out}}$.
Let $\Psi$ be the self-map of $\R^n\times\DSt{k}\times P$ equal to $\Theta_{\mathrm{ramp}}$ over $\{T_1>0\}$ and to the identity over $\{T_1=0\}$.
Since $T_1\leq\mu(T_1,p)\leq1$, and $\chi_w(r)$ is $0$ for $r\leq r_{\mathrm{ramp}}(w)$ and $1$ for $r\geq r_{\mathrm{ramp}}(w)+h_{\mathrm{ramp}}$, the map $\Psi$ is the identity on $\{T_1=0\text{ or }\norm{y}_\infty\leq r_{\mathrm{ramp}}(T_1)\}$ and equals $\id_{\R^n}\times\Theta$ on $\{T_1>0,\ \norm{y}_\infty\geq r_{\mathrm{ramp}}(T_1)+h_{\mathrm{ramp}}\}$.
On the two open subsets $\Omega_{\mathrm{in}}=\{T_1=0\text{ or }\norm{y}_\infty<a_0(T_1)\}$ and $\Omega_{\mathrm{out}}=\{T_1>0\text{ and }\norm{y}_\infty>r_{\mathrm{ramp}}(T_1)+h_{\mathrm{ramp}}\}$ of $\R^n\times\DSt{k}\times P$, consider the following partitions.
\lk{proposition.24.4.26}{Proposition\nobreakspace 24.4.26\null } shows that they agree on $\Omega_{\mathrm{in}}\cap\Omega_{\mathrm{out}}$ and glue to a unique object of $\PLStrat$ with these restrictions, the \emph{tame collar ramp} $W=\operatorname{Ramp}_{\mathrm{tame}}(A,E_{\mathrm{out}},\mu;R,\eta)$.
\begin{enumerate}[label=\textup{(\arabic*)}]
  \item\ilb{item:gnerve-tame-ramp-inner-part} On $\Omega_{\mathrm{in}}$, $W$ is the restriction of $\Psi^*\widehat A$; in terms of component restrictions (\lk{section*.1381}{Lemma\nobreakspace 13.3.3\null \nobreakspace\textup{{\textup  {(i)}}\null }}),
  \[
    W=
    \left\{\begin{equations*}[l'l][t]
      \widehat A, & T_1=0\text{ or }\norm{y}_\infty\leq r_{\mathrm{ramp}}(T_1),\\
      \Theta_{\mathrm{ramp}}^*\widehat A, & T_1>0,\ r_{\mathrm{ramp}}(T_1)\leq\norm{y}_\infty\leq r_{\mathrm{ramp}}(T_1)+h_{\mathrm{ramp}},\\
      \Theta^*\widehat A, & T_1>0,\ r_{\mathrm{ramp}}(T_1)+h_{\mathrm{ramp}}\leq\norm{y}_\infty<a_0(T_1).
    \end{equations*}\right.
  \]
  \item\ilb{item:gnerve-tame-ramp-outer-shell-zoom-part} On $\Omega_{\mathrm{out}}$, $W$ is the shell zoom $\Zoom_{\mathrm{shell}}(\Theta^*\widehat A,\Theta^*E_{\mathrm{out}},T_1;R,\eta)$ of \lk{construction.24.4.14}{Construction\nobreakspace 24.4.14\null } with $U_{\mathrm{in}}=\{T_1>0\}\times P$.
\end{enumerate}
\end{construction}

\begin{proposition}[The tame collar ramp is a tame escape family between $\widehat A$ and $E_{\mathrm{out}}$]
\label{prop:gnerve-tame-collar-ramp}
Let $(A,\mu,E_{\mathrm{out}})$ be tame ramp data on $\DSt{k}\times P$ with constants $(R,\eta_0,\Lambda)$ (\lk{definition.24.4.23}{Definition\nobreakspace 24.4.23\null }) and tame collar ramp $W=\operatorname{Ramp}_{\mathrm{tame}}(A,E_{\mathrm{out}},\mu;R,\eta)$ (\lk{construction.24.4.25}{Construction\nobreakspace 24.4.25\null }), and let $1\leq\Lambda_A\leq M_A$ be the constants of \lk{lemma.24.4.24}{Lemma\nobreakspace 24.4.24\null }.
\begin{enumerate}[label=\textup{(\roman*)}]
  \item\ilb{item:gnerve-tame-collar-ramp-gluing-tameness}
    The two pieces of $W$ agree on $\Omega_{\mathrm{in}}\cap\Omega_{\mathrm{out}}$ and glue to a unique $W\in\PLStrat$ with these restrictions, and $W\in\Past_{\mathrm{tame},\Lambda_W}^+(\FlagR{n}\times\DSt{k}\times P)$ with
    \[
      \Lambda_W=\max\Bigl\{\Lambda_A,\ M_A\max\Bigl(1,\frac{16}{\eta R}\Bigr),\ \lambda\Lambda_A\Bigl(1+\frac{16}{\eta}\Bigr)+\frac{16}{\eta},\ \lambda\Lambda\Bigr\}.
    \]
  \item\ilb{item:gnerve-tame-collar-ramp-fixed-core-uniform}
    We have $W=\widehat A$ on $D_{R(1+\frac18\eta)}\times\DSt{k}\times P$ and on $\R^n\times\{e_0\}\times P$.
    In particular, $D_R$ has two-sided normal collar width at least $\tfrac18R\eta$ in $W$ (\lk{lemma.17.1.10}{Lemma\nobreakspace 17.1.10\null }).
  \item\ilb{item:gnerve-tame-collar-ramp-prescribed-outer-directed-tail}
    We have $W=E_{\mathrm{out}}$ on $\R^n\times\Delta^{[1,k]}\times P$.
\end{enumerate}
\end{proposition}
\begin{proof}[prf:gnerve-tame-collar-ramp]
Write $B_0=\DSt{k}\times P$, $b=(t,p)$, $w=T_1(t)$, and $u=\norm{y}_\infty$, and put $r=r_{\mathrm{ramp}}(w)$ for $w>0$ and $h=h_{\mathrm{ramp}}=\tfrac{1}{16}\eta R$.
All restrictions are component restrictions, so they commute with pullbacks by \lk{section*.1381}{Lemma\nobreakspace 13.3.3\null \nobreakspace\textup{{\textup  {(i)}}\null }}.
By \lk{construction.24.4.8}{Construction\nobreakspace 24.4.8\null } and \lk{section*.2818}{Lemma\nobreakspace 24.4.10\null \nobreakspace\textup{{\textup  {(ii)}}\null }}, $L$ is PL on $(0,1]$, $L\geq1$, and $L(w)\to\infty$ as $w\to0^+$; hence, by \lk{section*.2809}{Construction\nobreakspace 24.4.8\null \nobreakspace\textup{{\textup  {(3)}}\null }},
\[
  R<R\Bigl(1+\frac{\eta}{8}\Bigr)\leq r<r+h\leq R\Bigl(1+\frac{3\eta}{16}\Bigr)L(w)<a_0(w)=R\Bigl(1+\frac{\eta}{4}\Bigr)L(w).
\]

\emph{Step~1: shell-zoom data.}
Put $U=\{w>0\}\subseteq B_0$.
Regarded as a map to $B_0$, as for $\widehat A$ and for $E_{\mathrm{out}}$ in case~\lk{section*.2863}{\textup{{\textup  {(3)}}\null }\nobreakspace \textup{{\textup  {(b)}}\null }}, the map $\Theta$ replaces $T_1$ by $\mu(w,p)\in[w,1]$ (\lk{section*.2860}{Definition\nobreakspace 24.4.23\null \nobreakspace\textup{{\textup  {(2)}}\null }}), so it maps each row $\Row_j^k\times P$ of $U$, where $j\geq1$, into the row $j$.
In case~\lk{section*.2862}{\textup{{\textup  {(3)}}\null }\nobreakspace \textup{{\textup  {(a)}}\null }}, $\mu\equiv1$ and the target $\Delta^{[1,k]}\times P$ of $E_{\mathrm{out}}$ has the cumulative coordinates $(T_2,\ldots,T_k)$, so $\Theta$ maps the row $j$ into the row $j-1$ of degree $k-1$.
In each case the reduced coordinate is $T_{>j}$ on both sides, and the new row coordinates depend only on $(T_{\leq j},p)$, if we use $0<\delta<T_j(t)$ for the positive rows in \lk{construction.13.4.6}{Construction\nobreakspace 13.4.6\null }; for the tail target and $j=1$, the row coordinate is a point and the reduced coordinate is all of $(T_2,\ldots,T_k)$, which is empty if $k=1$.
Hence $\id_{\R^n}\times\Theta$ is trailing for the target families (\lk{lemma.13.4.45}{Lemma\nobreakspace 13.4.45\null }, \lk{definition.13.5.5}{Definition\nobreakspace 13.5.5\null }), and $\Theta^*\widehat A$ and $\Theta^*E_{\mathrm{out}}$ are flagged-stratified partitions of $\R^n\times U$ with the relative spatial dimensions of the targets (\lk{section*.1488}{Lemma\nobreakspace 13.5.9\null \nobreakspace\textup{{\textup  {(i)}}\null }}, \lk{section*.1466}{Lemma\nobreakspace 13.4.45\null \nobreakspace\textup{{\textup  {(i)}}\null }}).
Their fibres at $b$ are the fibres of the targets at $\Theta(b)$, hence finite polyhedral (\lk{lemma.24.4.24}{Lemma\nobreakspace 24.4.24\null }, \lk{notation.24.1.13}{Notation\nobreakspace 24.1.13\null }).
A row chart of spatial dimension $a$ of a target at the image point gives, by \lk{lemma.11.2.45}{Lemma\nobreakspace 11.2.45\null } along $(v,b)\mapsto(v,\Theta(b))$ for $v\in\R^a$, a cone chart over the component through the point of the inverse image of its base.
Its zero section is the inverse image there of the target stratum in the chart, hence connected, and it is the intersection of the chart image with the stratum of the point, so this is a row chart (\lk{definition.13.2.16}{Definition\nobreakspace 13.2.16\null }).
At fixed $b$, each of its leaves lies in a leaf of the target chart at $\Theta(b)$, so its slopes are at most $\Lambda_A$ and $\Lambda$, respectively (\lk{lemma.24.4.24}{Lemma\nobreakspace 24.4.24\null }, \lk{section*.2861}{Definition\nobreakspace 24.4.23\null \nobreakspace\textup{{\textup  {(3)}}\null }}, \lk{definition.24.1.12}{Definition\nobreakspace 24.1.12\null }).
The two families agree on $D_{R(1+\frac34\eta)}\times U$ by the agreement in case~\lk{section*.2862}{\textup{{\textup  {(3)}}\null }\nobreakspace \textup{{\textup  {(a)}}\null }} or~\lk{section*.2863}{\textup{{\textup  {(3)}}\null }\nobreakspace \textup{{\textup  {(b)}}\null }} of \lk{definition.24.4.23}{Definition\nobreakspace 24.4.23\null }.

We check the clamp condition for $\Theta^*\widehat A$.
Let $c_R=\clamp_{D_R}$, fix $(y,b)\in\R^n\times U$, and move the coordinates $y_i$ with $\abs{y_i}>R$ one at a time to $\operatorname{sgn}(y_i)R$.
Over $\Theta(b)$, each of these segments lies in the signed end $\{\operatorname{sgn}(y_i)x_i>R-\eta_0\}$, hence in one piece of $\widehat A$ by \lk{section*.2859}{Definition\nobreakspace 24.4.23\null \nobreakspace\textup{{\textup  {(1)}}\null }}.
Successive segments meet, so the path from $(y,b)$ to $(c_R(y),b)$ lies in one component of the inverse image of a piece of $\widehat A$, that is, in one piece of $\Theta^*\widehat A$, also when the path is constant.
Hence every piece of $\Theta^*\widehat A$ is connected and equal to its own inverse image under $c_R\times\id_U$, and
\[
  \Theta^*\widehat A=(c_R\times\id_U)^*\Theta^*\widehat A.
\]
Since $w$ is PL, $U$ is open and contains $\{0<w\leq\tfrac{15}{16}\}$, and $0<\eta\leq\tfrac{1}{16}$, the tuple $(w,U,\Theta^*\widehat A,\Theta^*E_{\mathrm{out}})$ is shell-zoom data with constants $(R,\eta,\Lambda_A,\Lambda)$ (\lk{definition.24.4.11}{Definition\nobreakspace 24.4.11\null }).
By \lk{proposition.24.4.21}{Proposition\nobreakspace 24.4.21\null }, its shell zoom $\mathcal Z$ is a tame flagged-stratified family on $\R^n\times U$ with finite polyhedral fibres and slopes at most $\max\{\lambda\Lambda_A(1+16/\eta)+16/\eta,\,\lambda\Lambda\}$.

\emph{Step~2: the inner model.}
Over $U$, the map $\Psi$ is PL, being locally given by finitely many minima and maxima of PL functions (\lk{construction.24.4.8}{Construction\nobreakspace 24.4.8\null }, \lk{section*.2860}{Definition\nobreakspace 24.4.23\null \nobreakspace\textup{{\textup  {(2)}}\null }}).
Since $r\to\infty$ as $w\to0^+$, $\Psi$ is the identity on a neighbourhood of every point with $w=0$, so $\Psi$ is PL on $\R^n\times B_0$ (\lk{section*.1265}{Lemma\nobreakspace 11.1.38\null \nobreakspace\textup{{\textup  {(i)}}\null }}).
Put $H=\Psi^*\widehat A$; by \lk{section*.2865}{Construction\nobreakspace 24.4.25\null \nobreakspace\textup{{\textup  {(1)}}\null }}, its restriction to $\Omega_{\mathrm{in}}$ is the inner piece of $W$.

We show that $\Psi$ is trailing for $\widehat A$ (\lk{definition.13.5.5}{Definition\nobreakspace 13.5.5\null }).
This is clear where $\Psi$ is locally the identity, so, since $r>R$, it remains to consider $e'_0=(y_0,t_0,p_0)$ with $T_1(t_0)>0$ and $\norm{y_0}_\infty>R$.
Let $t_0\in\Row_j^k$; then $j\geq1$, and since $\tau\geq T_1(t_0)>0$ and $T_{>1}$ is unchanged, the image $e_0=\Psi(e'_0)=(y_0,s_0,p_0)$ also lies over $\Row_j^k$.
Let $a=n-q$ be the relative spatial dimension of the stratum of $\widehat A$ through $e_0$.
If $q\geq1$, then, since $R-\eta_0$ is an end radius of $\widehat A$ (\lk{section*.2859}{Definition\nobreakspace 24.4.23\null \nobreakspace\textup{{\textup  {(1)}}\null }}), \lk{section*.1514}{Lemma\nobreakspace 13.6.10\null \nobreakspace\textup{{\textup  {(i)}}\null }} gives $\norm{(y_0)_{\leq q}}_\infty\leq R-\eta_0<\norm{y_0}_\infty$.
Hence $a\geq1$, and $\norm{y}_\infty=\norm{v}_\infty$ near $y_0$ for $v=\last_ay$; if $q=0$, the same holds with $v=y$.
Fix $0<\delta<T_j(t_0)\leq T_j(s_0)$, and use the cumulative row-reduction coordinates $(T_{\leq j},T_{>j})$ at $t_0$ and $s_0$ (\lk{section*.1395}{Construction\nobreakspace 13.4.6\null \nobreakspace\textup{{\textup  {(3)}}\null }}); since $j\geq1$, $T_1$ is a row coordinate.
Near $e'_0$, the map $\Psi$ fixes $y_{\leq q}$ and $T_{>j}$, and its new trailing, row, and parameter coordinates depend only on $(v,T_{\leq j},p)$.
Hence $\Psi$ is trailing for $\widehat A$, and $H$ is a coordinate-flag row germ on $\R^n\times B_0$ with the relative spatial dimensions of $\widehat A$ (\lk{section*.1488}{Lemma\nobreakspace 13.5.9\null \nobreakspace\textup{{\textup  {(i)}}\null }}).

Where $\Psi$ is locally the identity, $H$ has the row charts of $\widehat A$, with slopes at most $\Lambda_A$.
For $q=0$ there is nothing to bound.
Near $e'_0$ as above with $q\geq1$, apply \lk{lemma.11.2.45}{Lemma\nobreakspace 11.2.45\null } to a row chart of $\widehat A$ at $e_0$ with jointly $M_A$-Lipschitz leaf maps (\lk{proposition.24.1.14}{Proposition\nobreakspace 24.1.14\null }, \lk{lemma.24.4.24}{Lemma\nobreakspace 24.4.24\null }), along
\[
  (v,t,p)\longmapsto\bigl(v,(\tau(\norm{v}_\infty,t,p),T_{>1}(t)),p\bigr)
\]
on $\R^a\times\Row_j^k\times P$, and take the component through the base point of $e'_0$.
Using the compactness of the link, restrict to a small connected open base and a truncated cone, so that the chart image lies where $\norm{y}_\infty=\norm{v}_\infty$, and expand the cone again by \lk{lemma.11.2.24}{Lemma\nobreakspace 11.2.24\null }, for a finite triangulation of the link compatible with its strata (\lk{lemma.11.5.3}{Lemma\nobreakspace 11.5.3\null }, \lk{lemma.11.1.12}{Lemma\nobreakspace 11.1.12\null }); this only restricts and reindexes the leaves.
As in Step~1, the zero section is the intersection of the chart image with the stratum of $e'_0$, after shrinking inside the component of $e'_0$ of this intersection, which is open in the stratum (\lk{section*.1296}{Proposition\nobreakspace 11.2.31\null \nobreakspace\textup{{\textup  {(i)}}\null }}).
At fixed $b$, the clamp in $\chi_w$ and the minimum with $\mu(w,p)$ do not expand distances, so
\[
  \abs{\tau(\norm{v}_\infty,t,p)-\tau(\norm{v'}_\infty,t,p)}\leq h^{-1}\norm{v-v'}_\infty.
\]
Only the first cumulative coordinate of the base changes with $v$, so the joint estimate bounds the distance between the leading coordinates of two points on one leaf over $b$ by $M_A\max\{1,h^{-1}\}\norm{v-v'}_\infty$.
Hence the slopes of $H$ are at most $\max\{\Lambda_A,M_A\max(1,16/(\eta R))\}$.

\emph{Step~3: gluing.}
The sets $\Omega_{\mathrm{in}}$ and $\Omega_{\mathrm{out}}$ are open, and they cover $\R^n\times B_0$ by the displayed inequalities and since $a_0(w)\to\infty$ as $w\to0^+$.
On $\Omega_{\mathrm{in}}\cap\Omega_{\mathrm{out}}=\{w>0,\ r+h<u<a_0(w)\}$, we have $H=\Theta^*\widehat A$ by \lk{section*.2865}{Construction\nobreakspace 24.4.25\null \nobreakspace\textup{{\textup  {(1)}}\null }}.
There, $\mathcal Z=\Theta^*\widehat A$ where $w<\tfrac{15}{16}$, by \lk{section*.2844}{Lemma\nobreakspace 24.4.17\null \nobreakspace\textup{{\textup  {(ii)}}\null }}, since these points lie in $F_{\mathrm{core}}$ (\lk{construction.24.4.14}{Construction\nobreakspace 24.4.14\null }).
Where $w>\tfrac78$, we have $\mathcal Z=\Theta^*E_{\mathrm{out}}$ by \lk{section*.2845}{Lemma\nobreakspace 24.4.17\null \nobreakspace\textup{{\textup  {(iii)}}\null }}, and $L(w)=1$ by \lk{section*.2817}{Lemma\nobreakspace 24.4.10\null \nobreakspace\textup{{\textup  {(i)}}\null }} and \lk{section*.2808}{Construction\nobreakspace 24.4.8\null \nobreakspace\textup{{\textup  {(2)}}\null }}, so $u<a_0(w)=R(1+\tfrac14\eta)<R(1+\tfrac34\eta)$ and $\Theta^*E_{\mathrm{out}}=\Theta^*\widehat A$ there by Step~1.
These two open sets cover $\Omega_{\mathrm{in}}\cap\Omega_{\mathrm{out}}$, and the restrictions of $H$ and $\mathcal Z$ to it are objects of $\PLStrat$ (\lk{lemma.11.2.36}{Lemma\nobreakspace 11.2.36\null }) with connected and locally connected strata (\lk{section*.1296}{Proposition\nobreakspace 11.2.31\null \nobreakspace\textup{{\textup  {(i)}}\null }}), so they agree by \lk{lemma.13.3.5}{Lemma\nobreakspace 13.3.5\null }.

For $w>0$, put $c(w)=\tfrac12(r+h+a_0(w))$, so that $r+h<c(w)<a_0(w)$.
The function $f=\max\{-1,u-c(w)\}$, extended by $-1$ over $\{w=0\}$, is PL on $\R^n\times B_0$, because $c(w)\to\infty$ as $w\to0^+$, so that $f$ is locally constant near $\{w=0\}$ (\lk{section*.1265}{Lemma\nobreakspace 11.1.38\null \nobreakspace\textup{{\textup  {(i)}}\null }}).
By \lk{lemma.11.1.24}{Lemma\nobreakspace 11.1.24\null }, the sets $\{f\leq0\}$ and $\{f\geq0\}$ are closed subpolyhedra covering $\R^n\times B_0$, and they lie in $\Omega_{\mathrm{in}}$ and $\Omega_{\mathrm{out}}$, respectively.
Hence \lk{lemma.13.3.6}{Lemma\nobreakspace 13.3.6\null } glues $H|_{\Omega_{\mathrm{in}}}$ and $\mathcal Z|_{\Omega_{\mathrm{out}}}$ to a unique $W\in\PLStrat$ with these restrictions.
The strata of $W$ are the equivalence classes generated by strata of $H$ and of $\mathcal Z$, each of which lies over one row, so each stratum of $W$ lies over one row.
A row chart of $H$ or $\mathcal Z$ at a point, with image in $\Omega_{\mathrm{in}}$ or $\Omega_{\mathrm{out}}$, has a zero section that is open in the stratum of $W$ through the point, while its other pieces have larger dimension.
Since the strata of $W$ are PL manifolds of pure dimension (\lk{section*.1296}{Proposition\nobreakspace 11.2.31\null \nobreakspace\textup{{\textup  {(i)}}\null }}), it is a row chart of $W$, with the same slope bound.
Hence $W$ is a coordinate-flag row germ (\lk{definition.13.4.5}{Definition\nobreakspace 13.4.5\null }), that is, a flagged-stratified family (\lk{section*.1466}{Lemma\nobreakspace 13.4.45\null \nobreakspace\textup{{\textup  {(i)}}\null }}), and by Steps~1 and~2 its slopes are at most $\Lambda_W$, since $h^{-1}=16/(\eta R)$.

\emph{Step~4: assertions~\lk{section*.2868}{\textup{{\textup  {(ii)}}\null }} and~\lk{section*.2869}{\textup{{\textup  {(iii)}}\null }}.}
The set $\{w=0\text{ or }u\leq r\}$, on which $\Psi$ is the identity, lies in $\Omega_{\mathrm{in}}$ and contains $D_{R(1+\frac18\eta)}\times B_0$ and $\R^n\times\{e_0\}\times P$, since $r\geq R(1+\tfrac18\eta)$; there $W=H=\widehat A$.
Put $\delta=\tfrac18R\eta\leq\tfrac{1}{16}\eta_0$.
Each face collar $W_{J,\delta}^\epsilon(D_R)$ of \lk{definition.17.1.4}{Definition\nobreakspace 17.1.4\null } lies in $D_{R+\delta}$ and satisfies $\epsilon_jy_j>R-\eta_0$ for every $j\in J$.
Coordinate segments in the collar in these directions stay in one stratum of $\widehat A$ by \lk{section*.2859}{Definition\nobreakspace 24.4.23\null \nobreakspace\textup{{\textup  {(1)}}\null }}, hence in one piece of its restriction.
This gives the two-sided normal collar width by \lk{definition.17.1.6}{Definition\nobreakspace 17.1.6\null } and \lk{lemma.17.1.10}{Lemma\nobreakspace 17.1.10\null }.

Over the tail $\{w=1\}$, both $\mu(1,p)$ and $\tau$ equal $1$, so $\Theta$ and $\Psi$ are the identity there.
Hence $\mathcal Z=\Theta^*E_{\mathrm{out}}=E_{\mathrm{out}}$ on $\Omega_{\mathrm{out}}$ over the tail by \lk{section*.2845}{Lemma\nobreakspace 24.4.17\null \nobreakspace\textup{{\textup  {(iii)}}\null }}, and $H=\widehat A=E_{\mathrm{out}}$ on $\Omega_{\mathrm{in}}$ over the tail, since $u<a_0(1)=R(1+\tfrac14\eta)$ there.
The inclusion of the tail sends the row $j-1$ to the row $j$, so the pullbacks of $W$ and $E_{\mathrm{out}}$ along it are flagged-stratified with threshold zero (\lk{section*.1550}{Theorem\nobreakspace 13.9.1\null \nobreakspace\textup{{\textup  {(i)}}\null }}).
Their strata are connected and locally connected, so they agree on the whole tail by \lk{lemma.13.3.5}{Lemma\nobreakspace 13.3.5\null }.

\emph{Step~5: finite polyhedral fibres.}
For each $b\in B_0$, the fibre $W_b$ is flagged-stratified by \lk{section*.1550}{Theorem\nobreakspace 13.9.1\null \nobreakspace\textup{{\textup  {(i)}}\null }} for the map from a point to the row of $b$.
For $w=0$, it is a fibre of $\widehat A$.
For $w>0$, it is given by $H$ on $\{u\leq c(w)\}$ and by $\mathcal Z$ on $\{u\geq c(w)\}$.
At fixed $b$, the map $y\mapsto\Psi(y,b)$ is given by finitely many affine formulas selected by minima and maxima, since $r$, $h$, $w$, and $\mu(w,p)$ are fixed.
Cut $\R^n$ by the comparison hyperplanes of these formulas, by the hyperplanes $y_i=\pm c(w)$, by the inverse images under each affine formula of the hyperplanes of a finite polyhedral refinement of $\widehat A$ (\lk{lemma.24.4.24}{Lemma\nobreakspace 24.4.24\null }), and by the hyperplanes of a finite polyhedral refinement of the fibre $\mathcal Z_b$ (\lk{proposition.24.4.21}{Proposition\nobreakspace 24.4.21\null }), omitting constant tests.
The nonempty sign cells are finitely many relatively open convex polyhedra.
Each cell in $\{u\leq c(w)\}$ maps into one piece of $\widehat A$, and each cell in $\{u\geq c(w)\}$ lies in one piece of $\mathcal Z_b$.
By connectedness and \lk{section*.1381}{Lemma\nobreakspace 13.3.3\null \nobreakspace\textup{{\textup  {(i)}}\null }}, each cell lies in one piece of $W_b$, so $W_b$ is finite polyhedral (\lk{definition.24.1.2}{Definition\nobreakspace 24.1.2\null }).
Since $n\geq1$, all fibres are flag-compact by \lk{theorem.24.1.8}{Theorem\nobreakspace 24.1.8\null }.

\emph{Step~6: rowwise properness.}
Fix a row $S=\Row_j^k\times P$, an integer $0\leq d<n$, and a compact set $C\subseteq\R^d\times S$, which we may assume nonempty.
Put $Q=\pr_S(C)$, and let $M\geq0$ bound $\norm{\last_dy}_\infty$ for $(\last_dy,b)\in C$, the empty norm being zero for $d=0$.
For $j=0$, the claim follows from $W_S=\widehat A_S$ and \lk{section*.1507}{Definition\nobreakspace 13.6.4\null \nobreakspace\textup{{\textup  {(2)}}\null }}.
For $j\geq1$, $w$ has a positive minimum on $Q$, so $w(Q)\subseteq I_0\cup\cdots\cup I_N$ for some $N\geq0$.
Let $(y,b)\in W_S^{\leq d}$ lie over $C$ with $u>R\lambda^{N+1}(1+\eta)$.
Since $L(w)\leq\lambda^{K+1}$ on $I_K$, this implies $u>a_0(w)>r+h$, so $(y,b)\in\mathcal Z^{\leq d}$, as relative dimensions are unchanged by open restriction.
For $w\leq\tfrac{15}{16}$, choose $K\leq N$ with $w\in I_K$; then $u>R\lambda^{K+1}(1+\tfrac12\eta)$, and \lk{section*.2857}{Lemma\nobreakspace 24.4.22\null \nobreakspace\textup{{\textup  {(ii)}}\null }} with $q=n-d$ gives $(z,b)\in(\Theta^*E_{\mathrm{out}})^{\leq d}$ with
\[
  \norm{\last_dz}_\infty\leq\lambda^{-K}M\leq M,
  \qquad
  u\leq\lambda^{K+1}\norm{z}_\infty.
\]
For $w>\tfrac{15}{16}$, the same holds with $z=y$ by \lk{section*.2845}{Lemma\nobreakspace 24.4.17\null \nobreakspace\textup{{\textup  {(iii)}}\null }}.
By Step~1, $(z,\Theta(b))$ lies in the relative $d$-skeleton of $E_{\mathrm{out}}$ over its target row, in which $\Theta(Q)$ is compact.
Hence \lk{section*.1507}{Definition\nobreakspace 13.6.4\null \nobreakspace\textup{{\textup  {(2)}}\null }} for $E_{\mathrm{out}}$ over $[-M,M]^d\times\Theta(Q)$ bounds $\norm{z}_\infty$, and thus bounds $u$ by $\lambda^{N+1}$ times that bound.
Together with the excluded cube, this bounds the inverse image of $C$ in $W_S^{\leq d}$, which is closed in $\R^n\times Q$ by \lk{lemma.13.4.46}{Lemma\nobreakspace 13.4.46\null }, hence compact.
With Steps~3 and~5, this shows $W\in\Past_{\mathrm{tame},\Lambda_W}^+(\FlagR{n}\times\DSt{k}\times P)$ (\lk{definition.13.6.4}{Definition\nobreakspace 13.6.4\null }, \lk{notation.24.1.13}{Notation\nobreakspace 24.1.13\null }).
\end{proof}

\begin{lemma}[The tame collar ramp commutes with base change]
\label{lem:gnerve-tame-ramp-base-change}
Let $(A,\mu,E_{\mathrm{out}})$ be tame ramp data on $\DSt{k}\times P$ with tame collar ramp $W$ (\lk{construction.24.4.25}{Construction\nobreakspace 24.4.25\null }), let $f\colon P'\to P$ be a PL map of parameter polytopes, and put $g=\id_{\DSt{k}}\times f$.
Then $(g^*A,\mu\circ(\id_{[0,1]}\times f),g^*E_{\mathrm{out}})$ are tame ramp data on $\DSt{k}\times P'$ whose tame collar ramp is $g^*W$.
\end{lemma}
\begin{proof}[prf:gnerve-tame-ramp-base-change]
Put $B_0=\DSt{k}\times P$, $B'_0=\DSt{k}\times P'$, and $G=\id_{\R^n}\times g$.
Write $C$ for the base of $E_{\mathrm{out}}$, $C'=g^{-1}(C)$, and $g_C=g|_{C'}\colon C'\to C$.
In case~\lk{section*.2862}{\textup{{\textup  {(3)}}\null }\nobreakspace \textup{{\textup  {(a)}}\null }}, $g_C$ is $\id_{\Delta^{[1,k]}}\times f$, a map over $\DSt{k-1}$ also when $k=1$; in case~\lk{section*.2863}{\textup{{\textup  {(3)}}\null }\nobreakspace \textup{{\textup  {(b)}}\null }}, it is $g$.
Both $g$ and $g_C$ are stratified PL maps preserving each row index, since parameter polytopes carry the trivial partition (\lk{definition.11.2.39}{Definition\nobreakspace 11.2.39\null }).
Hence $E'_{\mathrm{out}}=g_C^*E_{\mathrm{out}}$ is a $\Lambda$-tame escape family over $C'$ by \lk{section*.2744}{Lemma\nobreakspace 24.2.24\null \nobreakspace\textup{{\textup  {(i)}}\null }}.
For these maps each target row has a single source row as inverse image, so base change is the component pullback on the total space (\lk{definition.13.3.2}{Definition\nobreakspace 13.3.2\null }).

Transport $D_R$ to the unit cube by $x\mapsto x/R$ (\lk{definition.17.1.5}{Definition\nobreakspace 17.1.5\null }); this spatial map commutes with base change by \lk{section*.1384}{Lemma\nobreakspace 13.3.3\null \nobreakspace\textup{{\textup  {(iv)}}\null }}.
Hence $A'=g^*A$ is normal by \lk{section*.1553}{Theorem\nobreakspace 13.9.1\null \nobreakspace\textup{{\textup  {(iv)}}\null }}, and a collar width $\delta\in(0,1)$ of the transported $A$ is also one of the transported $A'$ by \lk{section*.1537}{Lemma\nobreakspace 13.8.10\null \nobreakspace\textup{{\textup  {(i)}}\null }}.
With $\kappa(x)=R\beta_\delta^n(x/R)$, \lk{construction.17.1.12}{Construction\nobreakspace 17.1.12\null } and \lk{construction.13.8.12}{Construction\nobreakspace 13.8.12\null } give
\[
  \widehat{A'}=(\kappa\times\id_{B'_0})^*(A')^\circ=G^*(\kappa\times\id_{B_0})^*A^\circ=G^*\widehat A,
\]
where the middle equality follows by \lk{section*.1381}{Lemma\nobreakspace 13.3.3\null \nobreakspace\textup{{\textup  {(i)}}\null }}, because the interior inclusion and $\kappa$ act only on space.
This continuation belongs to $\Past(\FlagR{n}\times B'_0)$ by \lk{section*.2072}{Lemma\nobreakspace 17.1.14\null \nobreakspace\textup{{\textup  {(ii)}}\null }}.
For each $i$ and each sign $\epsilon$, every $x_i$-segment at a fixed base point in $\{\epsilon x_i>R-\eta_0\}$ maps into one stratum of $\widehat A$ by \lk{section*.2859}{Definition\nobreakspace 24.4.23\null \nobreakspace\textup{{\textup  {(1)}}\null }}; being connected, it lies in one stratum of $\widehat{A'}$.
Restriction to $D_{R(1+\frac34\eta)}\times C'$ commutes with pullback by \lk{section*.1381}{Lemma\nobreakspace 13.3.3\null \nobreakspace\textup{{\textup  {(i)}}\null }}, so $\widehat{A'}$ and $E'_{\mathrm{out}}$ agree there.
Finally, $\mu'(u,p')=\mu(u,f(p'))$ is PL with $u\leq\mu'(u,p')\leq1$, and $\mu'\equiv1$ in case~\lk{section*.2862}{\textup{{\textup  {(3)}}\null }\nobreakspace \textup{{\textup  {(a)}}\null }}.
Hence $(A',\mu',E'_{\mathrm{out}})$ are tame ramp data with the constants of $(A,\mu,E_{\mathrm{out}})$ (\lk{definition.24.4.23}{Definition\nobreakspace 24.4.23\null }).

Let primes denote the constructions of \lk{construction.24.4.25}{Construction\nobreakspace 24.4.25\null } for these data.
The radii $r_{\mathrm{ramp}}$, $h_{\mathrm{ramp}}$, and $a_0$ depend only on $(R,\eta)$ and $T_1$, and $G$ fixes $y$ and $t$.
Write $\Theta_C$ for $\Theta$ regarded as a map to $C$.
Since $\tau'(r,t,p')=\min\{\mu(T_1(t),f(p')),T_1(t)+\chi_{T_1(t)}(r)\}=\tau(r,t,f(p'))$, we have
\[
  g\circ\Theta'=\Theta\circ g,
  \qquad
  g_C\circ\Theta'_C=\Theta_C\circ g,
  \qquad
  G\circ\Psi'=\Psi\circ G.
\]
By \lk{section*.1381}{Lemma\nobreakspace 13.3.3\null \nobreakspace\textup{{\textup  {(i)}}\null }}, the shell-zoom data $(T_1,\{T_1>0\}\times P,\Theta^*\widehat A,\Theta_C^*E_{\mathrm{out}})$ of the outer part \lk{section*.2866}{\textup{{\textup  {(2)}}\null }} pull back along $G$ to the primed ones, and $\Psi'^*\widehat{A'}=G^*\Psi^*\widehat A$.
By \lk{lemma.24.4.18}{Lemma\nobreakspace 24.4.18\null }, $W'$ and $G^*W$ therefore agree on $G^{-1}(\Omega_{\mathrm{out}})=\Omega'_{\mathrm{out}}$, and by \lk{section*.2865}{Construction\nobreakspace 24.4.25\null \nobreakspace\textup{{\textup  {(1)}}\null }} they agree on $G^{-1}(\Omega_{\mathrm{in}})=\Omega'_{\mathrm{in}}$.
Both $W'$ and $G^*W$ are flagged-stratified families over $B'_0$ (\lk{section*.2867}{Proposition\nobreakspace 24.4.26\null \nobreakspace\textup{{\textup  {(i)}}\null }}, \lk{section*.2828}{Lemma\nobreakspace 24.4.13\null \nobreakspace\textup{{\textup  {(v)}}\null }}), so their strata are connected and locally connected (\lk{section*.1296}{Proposition\nobreakspace 11.2.31\null \nobreakspace\textup{{\textup  {(i)}}\null }}), and \lk{lemma.13.3.5}{Lemma\nobreakspace 13.3.5\null } gives $W'=G^*W$.
\end{proof}

Replacing the dyadic zoom of \lk{construction.19.1.8}{Construction\nobreakspace 19.1.8\null } by the shell zoom gives a box exhaustion with a uniform slope bound.

\begin{definition}[Collared box data]
\label{def:gnerve-box-exhaustion-data}
Let $n\geq1$, $k\geq0$, $0\leq m\leq k$, $\Lambda\geq0$, $\delta_m\in(0,1/4)$, and $\eta_0\in(0,1/4)$, let $P$ be a parameter polytope, and set $T_{k+1}\equiv0$.
Let $Z_m=\BZoom^{\mathrm{row}}_m$, $N_m(\varepsilon)$, and $w_m\colon\DSt{k}\times[0,1]_s\to[0,1]$ be as in \lk{construction.19.1.8}{Construction\nobreakspace 19.1.8\null }, and fix $\varepsilon_*\in(0,1/2]$, or $\varepsilon_*=1$ with $N_0(1)=\DSt{k}\times P$ when $m=0$.
\emph{Collared box data} at index $m$ consist of a box $B=\prod_{i=1}^n[-M_i,M_i]$ with $M_i\geq1$ for all $i$ and a family $E\in\Past_{\mathrm{tame},\Lambda}^+(\FlagR{n}\times\DSt{k}\times P)$ such that $B$ is collared in $E$ over $N_m(\varepsilon_*)$ with two-sided normal collar width $\eta_0$ (\lk{definition.17.1.6}{Definition\nobreakspace 17.1.6\null }, \lk{lemma.17.1.10}{Lemma\nobreakspace 17.1.10\null }) and $B$ avoids $E$ with margin $\tfrac12\eta_0$ over $Z_m$ (\lk{definition.19.1.9}{Definition\nobreakspace 19.1.9\null }).
Associated to these data are:
\begin{enumerate}[label=\textup{(\arabic*)}]
  \item\ilb{item:gnerve-box-exhaustion-data-rescaling}
    if $B=D_R$ is a cube, put $\operatorname{diag}_B=\id$; otherwise put $\operatorname{diag}_B=\diag(M_1,\ldots,M_n)\in\mathrm{Up}_n^{>0}$ and $R=1$; put $E^B=(\operatorname{diag}_B\times\id)^*E$ and
    \[
      \eta=\min\Bigl\{\frac{1}{16},\,\frac{\eta_0}{2\max_iM_i}\Bigr\},
      \qquad
      \eta_0'=\eta\min_iM_i;
    \]
  \item\ilb{item:gnerve-box-exhaustion-data-time-domain}
    $\tilde w_m(t,s)=\min\{1,w_m(t,s)/\varepsilon_*\}$ on $\DSt{k}\times P\times[0,1]_s$ and $U_{\mathrm{in}}=\operatorname{int}_{\DSt{k}\times P}(N_m(\varepsilon_*))\times[0,1]_s$;
  \item\ilb{item:gnerve-box-exhaustion-data-inner-family}
    for a fixed coordinatewise strictly increasing locally finite PL homeomorphism $\gamma\colon\R^n\xrightarrow{\cong}\operatorname{int}(D_{R(1+\eta)})$ depending only on $(R,\eta)$ and fixing $D_{R(1+\frac34\eta)}$,
    \[
      \widehat A=(\gamma\times\id)^*\bigl((E^B\times[0,1]_s)|_{\operatorname{int}(D_{R(1+\eta)})\times U_{\mathrm{in}}}\bigr).
    \]
\end{enumerate}
\end{definition}

\begin{lemma}[The rescaled box data are shell-zoom data]
\label{lem:gnerve-box-exhaustion-data}
Let $(E,B,\eta_0,\delta_m,\varepsilon_*)$ be collared box data at index $m$ on $\DSt{k}\times P$ with box $B=\prod_{i=1}^n[-M_i,M_i]$, tameness bound $\Lambda$, and associated objects $(E^B,R,\eta,\tilde w_m,U_{\mathrm{in}},\widehat A)$ (\lk{definition.24.4.28}{Definition\nobreakspace 24.4.28\null }).
Put $D=\operatorname{diag}_B$, $B_0=\DSt{k}\times(P\times[0,1]_s)$, $G=E^B\times[0,1]_s$, $U_+=\{\tilde w_m>0\}\subseteq B_0$, and
\[
  \kappa=\frac{\max_iM_i}{\min_iM_i},
  \qquad
  \Lambda'=\kappa\Lambda,
  \qquad
  \eta_*=\frac{\eta_0}{\max_iM_i}.
\]
\begin{enumerate}[label=\textup{(\roman*)}]
  \item\ilb{item:gnerve-box-exhaustion-data-diagonal}
    For every parameter polytope $Q$ and every $F\in\Past_{\mathrm{tame},\Lambda_1}^+(\FlagR{n}\times\DSt{k}\times Q)$, the pullbacks $(D\times\id)^*F$ and $(D^{-1}\times\id)^*F$ belong to $\Past_{\mathrm{tame},\kappa\Lambda_1}^+(\FlagR{n}\times\DSt{k}\times Q)$ (\lk{notation.24.1.13}{Notation\nobreakspace 24.1.13\null }).
    In particular, $E^B\in\Past_{\mathrm{tame},\Lambda'}^+(\FlagR{n}\times\DSt{k}\times P)$.
  \item\ilb{item:gnerve-box-exhaustion-data-collars}
    The cube $D_R$ is collared in $E^B$ with width $R\eta_*\geq2R\eta$ over $N_m(\varepsilon_*)$, and it avoids $E^B$ with margin $\tfrac12R\eta_*$ over $Z_m$.
  \item\ilb{item:gnerve-box-exhaustion-data-shell-data}
    The tuple $(\tilde w_m,U_{\mathrm{in}},\widehat A,G|_{\R^n\times U_+})$ is shell-zoom data on $B_0$ with constants $(R,\eta,\Lambda',\Lambda')$ (\lk{definition.24.4.11}{Definition\nobreakspace 24.4.11\null }), we have $\{\tilde w_m=0\}=Z_m\times\{1\}$, and $\widehat A$ and $G$ agree on $D_{R(1+\frac34\eta)}\times U_{\mathrm{in}}$.
  \item\ilb{item:gnerve-box-exhaustion-data-signed-ends}
    For every $1\leq i\leq n$ and $\epsilon\in\{-1,1\}$, $\widehat A$ is invariant under translation in $y_i$ on $\{\epsilon y_i>R(1-\eta)\}\times U_{\mathrm{in}}$.
  \item\ilb{item:gnerve-box-exhaustion-data-endpoint}
    The face-refined restriction $(E|_{Z_m})\|_B$ of the component-refined base restriction $E|_{Z_m}$ is normal (\lk{definition.17.1.4}{Definition\nobreakspace 17.1.4\null }), and, identifying $Z_m\times\{1\}$ with $Z_m$,
    \[
      (D^{-1}\times\id_{Z_m})^*\bigl(\widehat A|_{\R^n\times Z_m\times\{1\}}\bigr)=\operatorname{ext}\bigl((E|_{Z_m})\|_B\bigr).
    \]
\end{enumerate}
\end{lemma}
\begin{proof}[prf:gnerve-box-exhaustion-data]
\emph{Assertion~\lk{section*.2875}{\textup{{\textup  {(i)}}\null }}.}
Write $D=\diag(c_1,\ldots,c_n)$ with $c_i=M_i/R$; this includes the cube case, where every $c_i=1$ (\lk{section*.2872}{Definition\nobreakspace 24.4.28\null \nobreakspace\textup{{\textup  {(1)}}\null }}).
Let $D'\in\{D,D^{-1}\}$.
The map $D'\times\id$ is a PL flag homeomorphism over the base (\lk{definition.13.2.3}{Definition\nobreakspace 13.2.3\null }), so $(D'\times\id)^*F$ is an escape family by \lk{lemma.18.1.15}{Lemma\nobreakspace 18.1.15\null }.
Each of its fibres is the pullback of a fibre of $F$ by the linear isomorphism $D'$ (\lk{section*.1381}{Lemma\nobreakspace 13.3.3\null \nobreakspace\textup{{\textup  {(i)}}\null }}), which carries a finite partition into relatively open convex polyhedra to another one (\lk{definition.24.1.2}{Definition\nobreakspace 24.1.2\null }).
For a row chart of $F$ of spatial dimension $a=n-q$ with slopes at most $\Lambda_1$, precompose in the trailing variables with the last $a$ diagonal entries of $D'$ and postcompose in space with $D'^{-1}$.
The two changes cancel on the trailing projection, and $D'^{-1}$ carries the pieces and the zero section, so this is a row chart of $(D'\times\id)^*F$ (\lk{definition.13.2.16}{Definition\nobreakspace 13.2.16\null }).
Two points $x,y$ on one of its leaves have images $D'x,D'y$ on one leaf of the old chart (\lk{definition.24.1.11}{Definition\nobreakspace 24.1.11\null }), so, if $c_-$ and $c_+$ denote the smallest and the largest diagonal entry of $D'$,
\[
  c_-\norm{(x-y)_{\leq q}}_\infty
  \leq\norm{(D'x-D'y)_{\leq q}}_\infty
  \leq\Lambda_1\norm{(D'x-D'y)_{>q}}_\infty
  \leq\Lambda_1c_+\norm{(x-y)_{>q}}_\infty.
\]
Since $c_+/c_-=\kappa$, the slopes are at most $\kappa\Lambda_1$ (\lk{definition.24.1.12}{Definition\nobreakspace 24.1.12\null }), also for $q\in\{0,n\}$, where the norm of the empty tuple is zero.

\emph{Assertion~\lk{section*.2876}{\textup{{\textup  {(ii)}}\null }}.}
We have $0<\eta_*<\tfrac14$, $\eta=\min\{\tfrac{1}{16},\tfrac12\eta_*\}$, and $c_iR\eta_*\leq\eta_0$ for every $i$.
Since $D$ matches the signed endpoints of $D_R$ and of $B$ and maps interior coordinates to interior coordinates, $D(W_{J,R\eta_*}^\epsilon(D_R))\subseteq W_{J,\eta_0}^\epsilon(B)$ for every face (\lk{definition.17.1.4}{Definition\nobreakspace 17.1.4\null }).
Over $N_m(\varepsilon_*)$, each coordinate segment in a direction $j\in J$ in the source collar maps into such a segment in the target collar, hence into one stratum of $E$ (\lk{definition.17.1.6}{Definition\nobreakspace 17.1.6\null }, \lk{lemma.17.1.7}{Lemma\nobreakspace 17.1.7\null }); being connected, it lies in one piece of $E^B$.
Hence $D_R$ is collared in $E^B$ with width $R\eta_*\geq2R\eta$ over $N_m(\varepsilon_*)$.
If a point $y$ of the relative $(n-i)$-skeleton of $E^B$ over $Z_m$ violated avoidance with margin $\tfrac12R\eta_*$, then $Dy$ would lie in the relative $(n-i)$-skeleton of $E$ (\lk{lemma.18.1.13}{Lemma\nobreakspace 18.1.13\null }) and satisfy
\[
  \abs{(Dy)_i}\geq M_i-\tfrac12c_iR\eta_*\geq M_i-\tfrac12\eta_0,
  \qquad
  \abs{(Dy)_j}\leq M_j+\tfrac12\eta_0\quad(j>i),
\]
contradicting \lk{definition.19.1.9}{Definition\nobreakspace 19.1.9\null }, also when $i=n$.

\emph{The time and the inner domain.}
By \lk{section*.2301}{Construction\nobreakspace 19.1.8\null \nobreakspace\textup{{\textup  {(2)}}\null }} and \lk{section*.2873}{Definition\nobreakspace 24.4.28\null \nobreakspace\textup{{\textup  {(2)}}\null }}, $\tilde w_m$ is PL.
Its nonnegative summands all vanish exactly when $s=1$ and $T_1=0$ for $m=0$, or $s=1$, $T_{m+1}=0$, and $T_m\geq1-\delta_m$ for $m\geq1$, so $\{\tilde w_m=0\}=Z_m\times\{1\}$ (\lk{section*.2300}{Construction\nobreakspace 19.1.8\null \nobreakspace\textup{{\textup  {(1)}}\null }}).
If $\tilde w_m<1$, the sum before truncation is less than $\varepsilon_*\leq1$, so $T_1<\varepsilon_*$ for $m=0$, and $T_{m+1}<\varepsilon_*$ and $T_m>1-\delta_m-\varepsilon_*\delta_m$ for $m\geq1$.
These strict inequalities put the point into $U_{\mathrm{in}}$, which is open in $B_0$; this includes $m=k$, where $T_{k+1}=0$, and for $m=0$ and $\varepsilon_*=1$ the set $U_{\mathrm{in}}$ is all of $B_0$.
In particular, $U_{\mathrm{in}}$ contains $\{0<\tilde w_m\leq\tfrac{15}{16}\}$.

\emph{The outer family.}
The product $P\times[0,1]_s$ is a parameter polytope (\lk{definition.11.2.39}{Definition\nobreakspace 11.2.39\null }).
Forgetting $s$ is a row-preserving PL projection whose pullback of $E^B$ is $G$, since products of strata with the interval are connected, so $G$ is flagged-stratified by \lk{section*.1550}{Theorem\nobreakspace 13.9.1\null \nobreakspace\textup{{\textup  {(i)}}\null }}.
Products of row charts of $E^B$ with the interval in the base are row charts of $G$ with the same leaves at fixed parameters, and each fibre of $G$ is a fibre of $E^B$, so $G$ is $\Lambda'$-tame with finite polyhedral fibres by~\lk{section*.2875}{\textup{{\textup  {(i)}}\null }}.
Row charts with slopes at most $\Lambda'$ can be taken inside every prescribed neighbourhood of their centre.
Indeed, the inverse image of such a neighbourhood contains a connected relatively open base neighbourhood times a truncated cone, by local connectedness of the row and compactness of the link.
Reparametrize the cone by \lk{lemma.11.2.24}{Lemma\nobreakspace 11.2.24\null }, for a finite triangulation of the link compatible with its strata (\lk{lemma.11.5.3}{Lemma\nobreakspace 11.5.3\null }, \lk{lemma.11.1.12}{Lemma\nobreakspace 11.1.12\null }), or by the identity for an empty link.
The new leaves lie in the old ones, and the zero section is connected and still the intersection of the chart image with the central stratum.
Thus open restriction preserves flagged stratification (\lk{lemma.13.4.45}{Lemma\nobreakspace 13.4.45\null }) and the slope bound, and it preserves the fibres by \lk{section*.1381}{Lemma\nobreakspace 13.3.3\null \nobreakspace\textup{{\textup  {(i)}}\null }}; in particular, $G|_{\R^n\times U_+}$ is a $\Lambda'$-tame flagged-stratified family with finite polyhedral fibres.

\emph{The inner family.}
Write $\gamma(y)=(\gamma_i(y_i))_i$ for the interval homeomorphisms of \lk{section*.2874}{Definition\nobreakspace 24.4.28\null \nobreakspace\textup{{\textup  {(3)}}\null }}.
Over all of $B_0$, $\gamma\times\id$ is a PL flag isomorphism onto $\operatorname{int}(D_{R(1+\eta)})\times B_0$, since each factor is PL and strictly increasing, so the pullback along it of the restriction of $G$ to this image is flagged-stratified (\lk{lemma.18.1.13}{Lemma\nobreakspace 18.1.13\null }).
Its restriction over $U_{\mathrm{in}}$ is $\widehat A$ by \lk{section*.1381}{Lemma\nobreakspace 13.3.3\null \nobreakspace\textup{{\textup  {(i)}}\null }}, hence flagged-stratified by \lk{lemma.13.4.45}{Lemma\nobreakspace 13.4.45\null }.
Since $\gamma$ fixes $D_{R(1+\frac34\eta)}$, the families $\widehat A$ and $G$ agree on $D_{R(1+\frac34\eta)}\times U_{\mathrm{in}}$, in particular over $U_{\mathrm{in}}\cap U_+$.

\emph{Assertion~\lk{section*.2878}{\textup{{\textup  {(iv)}}\null }}.}
Consider a segment varying $y_i$ in $\{\epsilon y_i>R(1-\eta)\}$ at a fixed parameter in $U_{\mathrm{in}}$.
Its image under $\gamma$ satisfies $R(1-\eta)<\epsilon\gamma_i(y_i)<R(1+\eta)$, since $\gamma_i$ is increasing and fixes $\epsilon R(1-\eta)$.
Let $J$ consist of $i$ and all $j\neq i$ with $\abs{y_j}\geq R$, with the sign $\epsilon$ at $i$ and the sign of $y_j$ at $j$.
For $j\in J\setminus\{i\}$ we have $R\leq\abs{\gamma_j(y_j)}<R(1+\eta)$ with unchanged sign, while the coordinates outside $J$ are fixed and lie in $(-R,R)$.
Hence the image is a coordinate segment in the face collar $W_{J,2R\eta}^\epsilon(D_R)$, also at a corner, and it lies in one stratum of $G$ by~\lk{section*.2876}{\textup{{\textup  {(ii)}}\null }}, since the parameter lies in $N_m(\varepsilon_*)\times[0,1]_s$.
The segment is connected in the inverse image of that stratum, so it lies in one piece of $\widehat A$ (\lk{definition.13.2.9}{Definition\nobreakspace 13.2.9\null }).

\emph{Assertion~\lk{section*.2877}{\textup{{\textup  {(iii)}}\null }}.}
Moving the coordinates $y_i$ with $\abs{y_i}>R$ one at a time to $\operatorname{sgn}(y_i)R$ uses only such segments.
Thus every point and its image under $C=\clamp_{D_R}\times\id_{U_{\mathrm{in}}}$ lie in one piece of $\widehat A$, and each piece, being connected, equals its own inverse image under $C$, so $\widehat A=C^*\widehat A$.
Since $C$ takes values in the agreement cube, \lk{section*.1381}{Lemma\nobreakspace 13.3.3\null \nobreakspace\textup{{\textup  {(i)}}\null }} also gives $\widehat A=C^*(G|_{\R^n\times U_{\mathrm{in}}})$, so each fibre of $\widehat A$ is the component pullback along $\clamp_{D_R}$ of the corresponding fibre of $G$.
Cut every coordinate line at $\pm R$ into two points and three open intervals; on each product of these pieces the clamp is affine.
The intersections of these products with the inverse images of the cells of a finite polyhedral refinement of the fibre of $G$ are finitely many relatively open convex polyhedra, each connected and contained in the inverse image of one piece, so they refine the fibre of $\widehat A$ (\lk{definition.24.1.2}{Definition\nobreakspace 24.1.2\null }).

Finally, fix $(y,b)\in\R^n\times U_{\mathrm{in}}$, and put $y'=\clamp_{D_{R(1+\eta/2)}}(y)$ and $e=y-y'$.
At $(y',b)$, choose a row chart of $G|_{\R^n\times U_{\mathrm{in}}}$ with slopes at most $\Lambda'$ inside $\operatorname{int}(D_{R(1+\frac34\eta)})\times U_{\mathrm{in}}$ and, for each $i$ with $e_i\neq0$, inside $\{\operatorname{sgn}(e_i)x_i>R\}$; these sets contain $(y',b)$, since every changed coordinate has signed value $R(1+\tfrac12\eta)$.
On the chart image, $G$ agrees with $\widehat A$, so this is also a row chart of $\widehat A$.
Translation by $e$ moves every point of the image within its stratum of $\widehat A$, changing the indicated coordinates one at a time inside their signed ends (\lk{section*.2878}{\textup{{\textup  {(iv)}}\null }}), so it matches the intersections with the strata, and their components, on the two images.
For spatial dimension $a$, precompose the chart in its trailing variable with $v\mapsto v-\last_ae$, and postcompose in space with $x\mapsto x+e$.
The trailing projection is again the identity, and all differences of leaf points are unchanged, so this is a row chart of $\widehat A$ at $(y,b)$ with slopes at most $\Lambda'$, also for $e=0$.
Together with the time, the outer family, and the agreement on $D_{R(1+\frac34\eta)}$, this shows that the tuple is shell-zoom data with constants $(R,\eta,\Lambda',\Lambda')$.

\emph{Assertion~\lk{section*.2879}{\textup{{\textup  {(v)}}\null }}.}
The set $Z_m\times\{1\}$ is a nonempty compact convex polytope in the row $m$ of $B_0$, containing $\{e_m\}\times P\times\{1\}$, by its defining inequalities.
Apply \lk{lemma.18.1.20}{Lemma\nobreakspace 18.1.20\null } to the pullback of $G$ along $\gamma\times\id_{B_0}$ above: its restriction $H=\widehat A|_{\R^n\times Z_m\times\{1\}}$ is flagged-stratified, and it keeps the signed segments of~\lk{section*.2878}{\textup{{\textup  {(iv)}}\null }} by connectedness, so $R(1-\eta)$ is an end radius of $H$ (\lk{definition.13.6.2}{Definition\nobreakspace 13.6.2\null }).
Since $R(1-\eta)<R$, \lk{section*.2071}{Lemma\nobreakspace 17.1.14\null \nobreakspace\textup{{\textup  {(i)}}\null }} gives $H=\operatorname{ext}(H\|_{D_R})$.
On $D_R$, $H$ agrees with $E^B|_{Z_m}$, and $D$ carries each open face of $D_R$ onto the corresponding open face of $B$, so $H\|_{D_R}=(D\times\id_{Z_m})^*((E|_{Z_m})\|_B)$ by \lk{definition.17.1.4}{Definition\nobreakspace 17.1.4\null }.
The box restriction $(E|_{Z_m})\|_B$ is normal by \lk{lemma.18.1.20}{Lemma\nobreakspace 18.1.20\null } and \lk{section*.2064}{Lemma\nobreakspace 17.1.10\null \nobreakspace\textup{{\textup  {(i)}}\null }}, since the collar segments persist over $Z_m\subseteq N_m(\varepsilon_*)$.
Hence \lk{section*.2069}{Lemma\nobreakspace 17.1.13\null \nobreakspace\textup{{\textup  {(ii)}}\null }} for $h=D\times\id$ gives $(D\times\id_{Z_m})^*\operatorname{ext}((E|_{Z_m})\|_B)=\operatorname{ext}(H\|_{D_R})=H$, which is the displayed formula.
\end{proof}

\begin{construction}[Tame box exhaustion]
\label{con:gnerve-box-exhaustion}
Given collared box data $(E,B,\eta_0,\delta_m,\varepsilon_*)$ (\lk{definition.24.4.28}{Definition\nobreakspace 24.4.28\null }), the \emph{tame box exhaustion} of $E$ is
\[
  \mathcal E=(\operatorname{diag}_B^{-1}\times\id)^*\Zoom_{\mathrm{shell}}\bigl(\widehat A,\,(E^B\times[0,1]_s)|_{\R^n\times\{\tilde w_m>0\}},\,\tilde w_m;\,R,\eta\bigr)
\]
on $\R^n\times\DSt{k}\times P\times[0,1]_s$, where the shell zoom is that of the shell-zoom data of \lk{section*.2877}{Lemma\nobreakspace 24.4.29\null \nobreakspace\textup{{\textup  {(iii)}}\null }} (\lk{construction.24.4.14}{Construction\nobreakspace 24.4.14\null }).
\end{construction}

\begin{proposition}[The tame box exhaustion starts at $E$ and ends over $Z_m$ at the continuation of the face-refined box restriction]
\label{prop:gnerve-tame-collar-exhaustion}
Let $(E,B,\eta_0,\delta_m,\varepsilon_*)$ be collared box data at index $m$ on $\DSt{k}\times P$ (\lk{definition.24.4.28}{Definition\nobreakspace 24.4.28\null }), and put $I=[0,1]_s$.
The tame box exhaustion $\mathcal E$ of $E$ (\lk{construction.24.4.30}{Construction\nobreakspace 24.4.30\null }) lies in $\Past_{\mathrm{tame}}^+(\FlagR{n}\times\DSt{k}\times(P\times I))$, satisfies $\mathcal E|_{s=0}=E$, and has the following properties.
\begin{enumerate}[label=\textup{(\roman*)}]
  \item\ilb{item:gnerve-tame-collar-exhaustion-stationary-regions-collars-during}
    We have $\mathcal E=E\times I$ on $B^{+\frac18\eta_0'}$, on $\{T_m\leq1-2\delta_m\}$ if $m\geq1$, and on $\Delta^{[m+1,k]}$ if $m<k$.
    Wherever $B$ has two-sided normal collar width $\eta_0$ in $E$, in particular over $N_m(\varepsilon_*)$, it has two-sided normal collar width at least $\tfrac18\eta_0'$ in $\mathcal E$, jointly over $I$, and in each slice $\mathcal E|_s$ (\lk{lemma.17.1.10}{Lemma\nobreakspace 17.1.10\null }).
  \item\ilb{item:gnerve-tame-collar-exhaustion-endpoint}
    The face-refined restriction $(E|_{Z_m})\|_B$ of the component-refined base restriction $E|_{Z_m}$ is normal (\lk{definition.17.1.4}{Definition\nobreakspace 17.1.4\null }), and
    \[
      \mathcal E|_{\R^n\times Z_m\times\{1\}}=\operatorname{ext}\bigl((E|_{Z_m})\|_B\bigr).
    \]
\end{enumerate}
\end{proposition}
\begin{proof}[prf:gnerve-tame-collar-exhaustion]
Write $X=\DSt{k}\times(P\times I)$, $w=\tilde w_m$, $U=U_{\mathrm{in}}$, $D=\operatorname{diag}_B$, and $G=E^B\times I$, and let $\kappa$, $\Lambda'$, and $\eta_*$ be as in \lk{lemma.24.4.29}{Lemma\nobreakspace 24.4.29\null }.
Let $\mathcal Z$ be the shell zoom of the shell-zoom data of \lk{section*.2877}{Lemma\nobreakspace 24.4.29\null \nobreakspace\textup{{\textup  {(iii)}}\null }}, so that $\mathcal E=(D^{-1}\times\id_X)^*\mathcal Z$.
Its domain is all of $\R^n\times X$, since $\{w=0\}\subseteq U$ (\lk{construction.24.4.14}{Construction\nobreakspace 24.4.14\null }).
By \lk{proposition.24.4.21}{Proposition\nobreakspace 24.4.21\null }, $\mathcal Z$ is a $\Lambda_{\mathcal Z}$-tame flagged-stratified family with finite polyhedral fibres, where $\Lambda_{\mathcal Z}=\lambda\Lambda'(1+16/\eta)+16/\eta$, and its dimension label map $d_{\mathcal Z}$ is the label map of \lk{construction.24.4.14}{Construction\nobreakspace 24.4.14\null }.

\emph{Stationary regions.}
By \lk{section*.2845}{Lemma\nobreakspace 24.4.17\null \nobreakspace\textup{{\textup  {(iii)}}\null }}, $d_{\mathcal Z}=d_G$ and $\mathcal Z=G$ on $\{w\geq\tfrac78\}$.
By \lk{section*.2301}{Construction\nobreakspace 19.1.8\null \nobreakspace\textup{{\textup  {(2)}}\null }} and \lk{section*.2873}{Definition\nobreakspace 24.4.28\null \nobreakspace\textup{{\textup  {(2)}}\null }}, $w=1$ at $s=0$, where $1-s=1$; on $\{T_m\leq1-2\delta_m\}$ if $m\geq1$, where $\tfrac{1}{\delta_m}(1-\delta_m-T_m)\geq1$; and on $\Delta^{[m+1,k]}$ if $m<k$, where $T_{m+1}=1$.
On $D_{R(1+\frac14\eta)}\times\{w\leq\tfrac{15}{16}\}$, \lk{section*.2844}{Lemma\nobreakspace 24.4.17\null \nobreakspace\textup{{\textup  {(ii)}}\null }} gives $d_{\mathcal Z}=d_{\widehat A}$, and $d_{\widehat A}=d_G$ on $\operatorname{int}(D_{R(1+\frac34\eta)})\times U$ by \lk{section*.2877}{Lemma\nobreakspace 24.4.29\null \nobreakspace\textup{{\textup  {(iii)}}\null }} and \lk{section*.2827}{Lemma\nobreakspace 24.4.13\null \nobreakspace\textup{{\textup  {(iv)}}\null }}.
Hence $d_{\mathcal Z}=d_G$ on $D_{R(1+\frac14\eta)}\times X$, and $\mathcal Z=G$ there by \lk{section*.2826}{Lemma\nobreakspace 24.4.13\null \nobreakspace\textup{{\textup  {(iii)}}\null }}.
Under $D$, this cube extends beyond the $i$-th pair of faces of $B$ by $\tfrac14M_i\eta\geq\tfrac14\eta_0'$, so \lk{section*.1381}{Lemma\nobreakspace 13.3.3\null \nobreakspace\textup{{\textup  {(i)}}\null }} gives $\mathcal E=E\times I$ on $B^{+\frac18\eta_0'}$, at $s=0$, and on the regions of~\lk{section*.2881}{\textup{{\textup  {(i)}}\null }}.
Since $\tfrac18\eta_0'\leq\eta_0$ and every face collar of $B$ of width $\tfrac18\eta_0'$ lies in $B^{+\frac18\eta_0'}$, the coordinate segments of \lk{definition.17.1.6}{Definition\nobreakspace 17.1.6\null } lie in single pieces of $\mathcal E$, jointly over $I$, wherever they lie in single pieces of $E$, and by connectedness they lie in single pieces of each slice $\mathcal E|_s$ (\lk{lemma.17.1.11}{Lemma\nobreakspace 17.1.11\null }).
This proves $\mathcal E|_{s=0}=E$ and~\lk{section*.2881}{\textup{{\textup  {(i)}}\null }}.

\emph{The endpoint.}
Over $Z_m\times\{1\}=\{w=0\}$, we have $\mathcal Z=\widehat A$ by \lk{section*.2844}{Lemma\nobreakspace 24.4.17\null \nobreakspace\textup{{\textup  {(ii)}}\null }}, so \lk{section*.2879}{Lemma\nobreakspace 24.4.29\null \nobreakspace\textup{{\textup  {(v)}}\null }} and \lk{section*.1381}{Lemma\nobreakspace 13.3.3\null \nobreakspace\textup{{\textup  {(i)}}\null }} give~\lk{section*.2882}{\textup{{\textup  {(ii)}}\null }}.

\emph{Rowwise properness.}
Fix a row $S=\Row_j^k\times P\times I$, an integer $0\leq d<n$, and a compact set $C\subseteq\R^d\times S$, which we may assume nonempty.
Put $q=n-d$ and $Q=\pr_S(C)$, and choose $c_1\geq1$ bounding the sup norm on $\pr_{\R^d}(C)$, the norm of the empty tuple being zero.
The set
\[
  \mathcal K=\bigl\{(z,b)\in G_S^{\leq d}:b\in Q,\ \norm{\last_dz}_\infty\leq c_1\bigr\}
\]
is compact by \lk{section*.1507}{Definition\nobreakspace 13.6.4\null \nobreakspace\textup{{\textup  {(2)}}\null }} for $G$, since $[-c_1,c_1]^d\times Q$ is compact; choose $c_2\geq1$ bounding $\norm{z}_\infty$ on $\mathcal K$.
On the compact set $\mathcal K'=\{(z,b)\in\mathcal K:\norm{z}_\infty\geq R(1+\tfrac12\eta)\}$, the continuous function $\max\{w(b),\norm{\last_dz}_\infty\}$ has no zero.
Indeed, at a zero we would have $b\in Z_m\times\{1\}$, $j=m$, and $\last_dz=0$.
The largest index $i$ with $\abs{z_i}\geq R$ exists because $\norm{z}_\infty>R$, and $i\leq q$, so $(z,b)\in G_S^{\leq n-i}$ while $\abs{z_h}<R$ for all $h>i$.
This contradicts the avoidance of $G$ by $D_R$ with margin $\tfrac12R\eta_*$ over $Z_m\times I$, which follows from \lk{section*.2876}{Lemma\nobreakspace 24.4.29\null \nobreakspace\textup{{\textup  {(ii)}}\null }}, since $G$ has the relative skeleta of $E^B$ times $I$.
Let $\xi>0$ be the minimum of this function on $\mathcal K'$, or $\xi=1$ if $\mathcal K'$ is empty.

Now let $(y,b)\in\mathcal Z_S^{\leq d}$ with $(\last_dy,b)\in C$; we bound $\norm{y}_\infty$.
\begin{enumerate}[label=\textup{(\arabic*)}]
  \item If $w(b)>\tfrac78$, then $d_{\mathcal Z}=d_G$ at $(y,b)$, so $(y,b)\in\mathcal K$ and $\norm{y}_\infty\leq c_2$.
  \item If $(y,b)\in F_{\mathrm{core}}$, then $d_{\mathcal Z}(y,b)=d_{\widehat A}(y,b)$ by \lk{section*.2844}{Lemma\nobreakspace 24.4.17\null \nobreakspace\textup{{\textup  {(ii)}}\null }}, so the stratum of $\widehat A$ through $(y,b)$ has relative spatial dimension $a\leq d$.
  If $\abs{y_i}>R(1-\eta)$ for some $i\leq q$, then a short nonconstant segment through $y$ in the coordinate $i$ stays in that signed end, so it lies in one piece of $\widehat A$ by \lk{section*.2878}{Lemma\nobreakspace 24.4.29\null \nobreakspace\textup{{\textup  {(iv)}}\null }}.
  But $(\last_a,\pr_S)$ is constant on it, since $i\leq n-d\leq n-a$, contradicting the local injectivity of $(\last_a,\pr_S)$ on that stratum (\lk{lemma.13.2.17}{Lemma\nobreakspace 13.2.17\null }, \lk{lemma.13.4.45}{Lemma\nobreakspace 13.4.45\null }).
  Hence $\norm{y_{\leq q}}_\infty\leq R$, and $\norm{y}_\infty\leq\max\{R,c_1\}$.
  \item Otherwise $0<w(b)\leq\tfrac{15}{16}$ and $\norm{y}_\infty\geq a_0(w(b))$; choose $K\geq0$ with $w(b)\in I_K$ (\lk{section*.2805}{Construction\nobreakspace 24.4.8\null \nobreakspace\textup{{\textup  {(1)}}\null }}).
  If $\norm{y}_\infty\leq R\lambda^{K+1}(1+\tfrac12\eta)$, then \lk{section*.2856}{Lemma\nobreakspace 24.4.22\null \nobreakspace\textup{{\textup  {(i)}}\null }} gives $\norm{y}_\infty=\norm{\last_dy}_\infty\leq c_1$; for $d=0$ this case does not occur.
  Otherwise, \lk{section*.2857}{Lemma\nobreakspace 24.4.22\null \nobreakspace\textup{{\textup  {(ii)}}\null }} gives $z=\lambda^{-K}\phi_-^{(\alpha)}(y,r_K(w(b)))$ with
  \[
    (z,b)\in G_S^{\leq d},
    \qquad
    \norm{\last_dz}_\infty\leq\lambda^{-K}c_1,
    \qquad
    \norm{z}_\infty\geq\lambda^{-K-1}\norm{y}_\infty\geq R\Bigl(1+\frac{\eta}{2}\Bigr),
  \]
  since the open restriction to $\{w>0\}$ preserves relative spatial dimensions.
  Thus $(z,b)\in\mathcal K'$ and $\xi\leq\max\{2^{-K},\lambda^{-K}c_1\}\leq\lambda^{-K}c_1$, because $1<\lambda<2$ and $c_1\geq1$; consequently $\norm{y}_\infty\leq\lambda^{K+1}c_2\leq\lambda c_1c_2/\xi$.
\end{enumerate}
The inverse image of $C$ in $\mathcal Z_S^{\leq d}$ is closed in $\R^n\times Q$ by \lk{lemma.13.4.46}{Lemma\nobreakspace 13.4.46\null }, and bounded by these estimates, hence compact.
Every component-refined fibre of $\mathcal Z$ is flagged-stratified (\lk{section*.1550}{Theorem\nobreakspace 13.9.1\null \nobreakspace\textup{{\textup  {(i)}}\null }}) and finite polyhedral, hence flag-compact by \lk{theorem.24.1.8}{Theorem\nobreakspace 24.1.8\null }, so \lk{theorem.18.2.5}{Theorem\nobreakspace 18.2.5\null } gives $\mathcal Z\in\Past_{\mathrm{tame},\Lambda_{\mathcal Z}}^+(\FlagR{n}\times X)$.
By \lk{section*.2875}{Lemma\nobreakspace 24.4.29\null \nobreakspace\textup{{\textup  {(i)}}\null }}, $\mathcal E=(D^{-1}\times\id_X)^*\mathcal Z$ belongs to $\Past_{\mathrm{tame},\kappa\Lambda_{\mathcal Z}}^+(\FlagR{n}\times X)$.
\end{proof}

\begin{lemma}[The tame box exhaustion commutes with base change]
\label{lem:gnerve-box-exhaustion-base-change}
For collared box data $(E,B,\eta_0,\delta_m,\varepsilon_*)$ at index $m$ on $\DSt{k}\times P$ with tame box exhaustion $\mathcal E$ (\lk{definition.24.4.28}{Definition\nobreakspace 24.4.28\null }, \lk{construction.24.4.30}{Construction\nobreakspace 24.4.30\null }), the assignment $E\mapsto\mathcal E$ depends only on $(B,\eta_0,\delta_m,\varepsilon_*)$ and commutes strictly with base change along PL maps $P'\to P$.
\end{lemma}
\begin{proof}[prf:gnerve-box-exhaustion-base-change]
The maps $\operatorname{diag}_B$ and $\gamma$, the time $\tilde w_m$, and the inner domain $U_{\mathrm{in}}$ up to the factor $P$ depend only on $(B,\eta_0,\delta_m,\varepsilon_*)$, and hence so does the assignment $E\mapsto\mathcal E$.
Let $f\colon P'\to P$ be a PL map, put $g=\id_{\DSt{k}}\times f$ and $g_I=g\times\id_{[0,1]_s}$, and let $E'=g^*E$.
By \lk{section*.2744}{Lemma\nobreakspace 24.2.24\null \nobreakspace\textup{{\textup  {(i)}}\null }}, $E'\in\Past_{\mathrm{tame},\Lambda}^+(\FlagR{n}\times\DSt{k}\times P')$, and by \lk{lemma.17.1.11}{Lemma\nobreakspace 17.1.11\null } and \lk{lemma.18.1.19}{Lemma\nobreakspace 18.1.19\null } the collar and avoidance tests for $E'$ at $p'\in P'$ are those for $E$ at $f(p')$, so $(E',B,\eta_0,\delta_m,\varepsilon_*)$ are collared box data.
Their time is $\tilde w_m\circ g_I$ and their inner domain is $g_I^{-1}(U_{\mathrm{in}})$, and since $\gamma$ and $\operatorname{diag}_B$ act only on space, \lk{section*.1381}{Lemma\nobreakspace 13.3.3\null \nobreakspace\textup{{\textup  {(i)}}\null }} identifies their inner and outer inputs with the pullbacks along $\id_{\R^n}\times g_I$ of those for $E$.
By \lk{lemma.24.4.18}{Lemma\nobreakspace 24.4.18\null }, their shell zoom is the pullback of the shell zoom for $E$, and commuting $\operatorname{diag}_B^{-1}\times\id$ with this pullback by \lk{section*.1381}{Lemma\nobreakspace 13.3.3\null \nobreakspace\textup{{\textup  {(i)}}\null }} gives $\mathcal E'=g_I^*\mathcal E$.
\end{proof}

\begin{lemma}[In the cube case, the exhaustion ends at the tame collar ramp and preserves avoidance]
\label{lem:gnerve-cube-exhaustion}
Let $(E,B,\eta_0,\delta_0,\varepsilon_*)$ be collared box data at $m=0$ on $\DSt{k}\times P$ with $B=D_R$, $\varepsilon_*=1$, and tame box exhaustion $\mathcal E$ (\lk{definition.24.4.28}{Definition\nobreakspace 24.4.28\null }, \lk{construction.24.4.30}{Construction\nobreakspace 24.4.30\null }), and let $A=E\|_{D_R}$ be the face-refined restriction (\lk{definition.17.1.4}{Definition\nobreakspace 17.1.4\null }).
\begin{enumerate}[label=\textup{(\roman*)}]
  \item\ilb{item:gnerve-cube-exhaustion-endpoint-ramp}
    If $k\geq1$, then $(A,\mu_{\mathrm{id}},E)$ with $\mu_{\mathrm{id}}(u,p)=u$ are tame ramp data in case~\lk{section*.2863}{Definition\nobreakspace 24.4.23\null \nobreakspace\textup{{\textup  {(3)}}\null }\nobreakspace\textup{{\textup  {(b)}}\null }}, and
    \[
      \mathcal E|_{s=1}=\operatorname{Ramp}_{\mathrm{tame}}\bigl(A,\,E,\,\mu_{\mathrm{id}};\,R,\eta\bigr).
    \]
  \item\ilb{item:gnerve-cube-exhaustion-avoidance}
    For every $s\in[0,1]$, $D_R$ avoids $\mathcal E$ with margin $\tfrac18R\eta$ over $\{e_0\}\times P\times\{s\}$.
\end{enumerate}
\end{lemma}
\begin{proof}[prf:gnerve-cube-exhaustion]
Put $X=\DSt{k}\times P$ and $I=[0,1]_s$.
By \lk{definition.24.4.28}{Definition\nobreakspace 24.4.28\null }, \lk{section*.2300}{Construction\nobreakspace 19.1.8\null \nobreakspace\textup{{\textup  {(1)}}\null }}, and \lk{section*.2301}{Construction\nobreakspace 19.1.8\null \nobreakspace\textup{{\textup  {(2)}}\null }}, we have $N_0(1)=X$, $Z_0=\{e_0\}\times P$, $\operatorname{diag}_B=\id$, $U_{\mathrm{in}}=X\times I$, and
\[
  R\geq1,
  \qquad
  0<\eta_0<\tfrac14\leq\tfrac R4,
  \qquad
  \eta=\min\Bigl\{\frac{1}{16},\frac{\eta_0}{2R}\Bigr\},
  \qquad
  w=\tilde w_0=\min\{1,T_1+1-s\},
\]
with $T_1=0$ for $k=0$.
Since $D_R$ is collared in $E$ with width $\eta_0$ over all of $X$, $A$ is normal on $D_R$ by \lk{section*.2064}{Lemma\nobreakspace 17.1.10\null \nobreakspace\textup{{\textup  {(i)}}\null }}.

Let $V=\operatorname{int}(D_{R(1+\eta)})$, and put $H=(\gamma\times\id_X)^*(E|_{V\times X})$, so that the inner family $\widehat A$ of \lk{section*.2874}{Definition\nobreakspace 24.4.28\null \nobreakspace\textup{{\textup  {(3)}}\null }} is $H\times I$ (\lk{section*.1382}{Lemma\nobreakspace 13.3.3\null \nobreakspace\textup{{\textup  {(ii)}}\null }}).
The restriction $E|_{V\times X}$ is flagged-stratified by \lk{lemma.13.4.45}{Lemma\nobreakspace 13.4.45\null }, and $\gamma$ is a product of PL homeomorphisms of open intervals, so $H$ is flagged-stratified by \lk{section*.1477}{Lemma\nobreakspace 13.5.4\null \nobreakspace\textup{{\textup  {(ii)}}\null }} and \lk{proposition.13.5.3}{Proposition\nobreakspace 13.5.3\null }.
Since $\gamma$ fixes $D_{R(1+\frac34\eta)}$, $H$ agrees with $E$ there (\lk{section*.1381}{Lemma\nobreakspace 13.3.3\null \nobreakspace\textup{{\textup  {(i)}}\null }}).
We claim that $R-\eta_0$ is an end radius of $H$.
Consider a segment parallel to the $i$-th axis in a signed end $\{\epsilon_ix_i>R-\eta_0\}$ over a point of $X$.
Its image under $\gamma$ is a segment in $V$ in the same end, since $\gamma_i$ is increasing and fixes $\epsilon_i(R-\eta_0)$.
Let $J$ consist of $i$ and all $j\neq i$ for which the constant image coordinate has absolute value at least $R$, with the signs of the image coordinates.
Since $R\eta\leq\tfrac12\eta_0$, the image segment lies in $W_{J,\eta_0}^\epsilon(D_R)$, hence in one stratum of $E$ by \lk{definition.17.1.6}{Definition\nobreakspace 17.1.6\null }, and by connectedness the original segment lies in one piece of $H$.
This proves the claim (\lk{definition.13.6.2}{Definition\nobreakspace 13.6.2\null }), and since $R>R-\eta_0$, \lk{section*.2071}{Lemma\nobreakspace 17.1.14\null \nobreakspace\textup{{\textup  {(i)}}\null }} gives $H=\operatorname{ext}(H\|_{D_R})=\operatorname{ext}(A)$.

\emph{Assertion~\lk{section*.2885}{\textup{{\textup  {(i)}}\null }}.}
Suppose $k\geq1$.
The end radius $R-\eta_0$ of $\operatorname{ext}(A)=H$ gives \lk{section*.2859}{Definition\nobreakspace 24.4.23\null \nobreakspace\textup{{\textup  {(1)}}\null }}, the profile $\mu_{\mathrm{id}}$ is PL with $u=\mu_{\mathrm{id}}(u,p)\leq1$, and $E$ agrees with $H$ on $D_{R(1+\frac34\eta)}\times X$, so $(A,\mu_{\mathrm{id}},E)$ are tame ramp data with constants $(R,\eta_0,\Lambda)$ in case~\lk{section*.2863}{\textup{{\textup  {(3)}}\null }\nobreakspace \textup{{\textup  {(b)}}\null }} (\lk{definition.24.4.23}{Definition\nobreakspace 24.4.23\null }); let $W$ be their tame collar ramp.
Restriction to $s=1$ is base change along the PL map $P\to P\times I$, $p\mapsto(p,1)$, and $w(t,1)=T_1(t)$, so \lk{lemma.24.4.18}{Lemma\nobreakspace 24.4.18\null } shows that $\mathcal E|_{s=1}$ is the shell zoom of $(T_1,X,H,E|_{\R^n\times\{T_1>0\}})$, a flagged-stratified family by \lk{proposition.24.4.21}{Proposition\nobreakspace 24.4.21\null }.
For $T_1>0$, we have $\tau=\min\{T_1,T_1+\chi_{T_1}\}=T_1$, so $\Theta$ and $\Psi$ are identities (\lk{construction.24.4.25}{Construction\nobreakspace 24.4.25\null }).
Thus, on $\Omega_{\mathrm{out}}$, $W$ is the shell zoom of $(T_1,\{T_1>0\}\times P,H|_{\R^n\times\{T_1>0\}},E|_{\R^n\times\{T_1>0\}})$ (\lk{section*.2866}{Construction\nobreakspace 24.4.25\null \nobreakspace\textup{{\textup  {(2)}}\null }}).
Over $\{T_1>0\}$, its label map is given by the same formulas as that of $\mathcal E|_{s=1}$ (\lk{construction.24.4.14}{Construction\nobreakspace 24.4.14\null }, \lk{section*.2827}{Lemma\nobreakspace 24.4.13\null \nobreakspace\textup{{\textup  {(iv)}}\null }}), so the two have the same restriction to $\Omega_{\mathrm{out}}$ by \lk{section*.2826}{Lemma\nobreakspace 24.4.13\null \nobreakspace\textup{{\textup  {(iii)}}\null }}.
On $\Omega_{\mathrm{in}}$, $W$ is the restriction of $H$ (\lk{section*.2865}{Construction\nobreakspace 24.4.25\null \nobreakspace\textup{{\textup  {(1)}}\null }}).
The label map of $\mathcal E|_{s=1}$ is $d_H$ on $\Omega_{\mathrm{in}}\cap\{T_1<\tfrac{15}{16}\}$, which lies in $F_{\mathrm{core}}$, by \lk{section*.2844}{Lemma\nobreakspace 24.4.17\null \nobreakspace\textup{{\textup  {(ii)}}\null }}.
On $\Omega_{\mathrm{in}}\cap\{T_1>\tfrac78\}$ it is $d_E$ by \lk{section*.2845}{Lemma\nobreakspace 24.4.17\null \nobreakspace\textup{{\textup  {(iii)}}\null }}, and $d_E=d_H$ there by \lk{section*.2827}{Lemma\nobreakspace 24.4.13\null \nobreakspace\textup{{\textup  {(iv)}}\null }}, since $L(T_1)=1$ (\lk{section*.2817}{Lemma\nobreakspace 24.4.10\null \nobreakspace\textup{{\textup  {(i)}}\null }}, \lk{section*.2808}{Construction\nobreakspace 24.4.8\null \nobreakspace\textup{{\textup  {(2)}}\null }}) gives $\norm{y}_\infty<a_0(T_1)=R(1+\tfrac14\eta)<R(1+\tfrac34\eta)$.
Hence $\mathcal E|_{s=1}$ and $H$ have the same restriction to $\Omega_{\mathrm{in}}$ by \lk{section*.2826}{Lemma\nobreakspace 24.4.13\null \nobreakspace\textup{{\textup  {(iii)}}\null }}, and the uniqueness in \lk{section*.2867}{Proposition\nobreakspace 24.4.26\null \nobreakspace\textup{{\textup  {(i)}}\null }} gives $\mathcal E|_{s=1}=W$.

\emph{Assertion~\lk{section*.2886}{\textup{{\textup  {(ii)}}\null }}.}
Put $\varepsilon_0=\tfrac12\eta_0$ and $\varepsilon_1=\tfrac18R\eta\leq\tfrac18\varepsilon_0$.
If avoidance fails, \lk{definition.19.1.9}{Definition\nobreakspace 19.1.9\null } gives $b=(e_0,p,s)$, an index $1\leq i\leq n$, and $(y,b)\in\mathcal E^{\leq n-i}$ with $\abs{y_i}\geq R-\varepsilon_1$ and $\norm{y_{>i}}_\infty\leq R+\varepsilon_1$, the norm of the empty tuple being zero.
By \lk{proposition.24.4.21}{Proposition\nobreakspace 24.4.21\null }, the second entry of $d_{\mathcal E}(y,b)$ is at most $n-i$.
Put $w=w(b)=1-s$.
\begin{enumerate}[label=\textup{(\arabic*)}]
  \item If $w\geq\tfrac78$, then $d_{\mathcal E}(y,b)=d_{E\times I}(y,b)$ by \lk{section*.2845}{Lemma\nobreakspace 24.4.17\null \nobreakspace\textup{{\textup  {(iii)}}\null }}, so $(y,e_0,p)\in E^{\leq n-i}$, contradicting the avoidance of $E$ by $D_R$ with margin $\varepsilon_0>\varepsilon_1$ over $Z_0$.
  \item If $(y,b)\in F_{\mathrm{core}}$, then $d_{\mathcal E}(y,b)=d_{H\times I}(y,b)$ by \lk{section*.2844}{Lemma\nobreakspace 24.4.17\null \nobreakspace\textup{{\textup  {(ii)}}\null }}, so $(y,e_0,p)\in H^{\leq n-i}$, and \lk{section*.1514}{Lemma\nobreakspace 13.6.10\null \nobreakspace\textup{{\textup  {(i)}}\null }} for the end radius $R-\eta_0$ gives $\abs{y_i}\leq R-\eta_0<R-\varepsilon_1$, which is impossible.
  \item Otherwise $0<w<\tfrac78$ and $\norm{y}_\infty>a_0(w)$; choose $K\geq0$ with $w\in I_K$, and apply \lk{lemma.24.4.22}{Lemma\nobreakspace 24.4.22\null } with $q=i$.
  If $\norm{y}_\infty\leq R\lambda^{K+1}(1+\tfrac12\eta)$, then $\norm{y_{>i}}_\infty=\norm{y}_\infty\geq R\lambda^K(1+\tfrac14\eta)\geq R+2\varepsilon_1$, contrary to $\norm{y_{>i}}_\infty\leq R+\varepsilon_1$.
  Otherwise, the outer estimate gives a point $z$ with
  \[
    (z,e_0,p)\in E^{\leq n-i},
    \qquad
    \norm{z}_\infty\geq R+4\varepsilon_1,
    \qquad
    \norm{z_{>i}}_\infty\leq\lambda^{-K}\norm{y_{>i}}_\infty\leq R+\varepsilon_1,
  \]
  since the outer family has the relative skeleta of $E$ times $I$.
  The largest index $j$ with $\abs{z_j}>R+\varepsilon_1$ exists and satisfies $j\leq i$, so $(z,e_0,p)\in E^{\leq n-j}$ (\lk{notation.13.2.14}{Notation\nobreakspace 13.2.14\null }).
  But $\abs{z_j}>R-\varepsilon_0$ and $\abs{z_\ell}\leq R+\varepsilon_1<R+\varepsilon_0$ for every $\ell>j$, contradicting the avoidance of $E$ by $D_R$ over $Z_0$ at the index $j$. \qedhere
\end{enumerate}
\end{proof}

Avoidance at the vertex, as in~\lk{section*.2886}{\textup{{\textup  {(ii)}}\null }} of \lk{lemma.24.4.33}{Lemma\nobreakspace 24.4.33\null }, together with collars over the suffix, is the condition~\textup{(S-Esc-avoid)} of the following definition; the tame core chains are built from it.

\needspace{4\baselineskip}
\begin{definition}[Avoidance and tame core chains]
\label{def:gnerve-avoid-core-chains}
Let $n,k\geq0$.
For $n=0$ and all $p\geq0$, set
\begin{equations*}[rL]
  (\CoreCh_k^{\mathrm{avoid}})_p&=(\CoreCh_k^{\mathrm{avoid,tame}})_p=(\CoreCh_k^{\mathrm{tame}})_p=\ast,\\
  (\CoreCh_k^{\mathrm{fix,avoid}})_p&=(\CoreCh_k^{\mathrm{fix,avoid,tame}})_p=\ast.
\end{equations*}
Assume $n\geq1$ and $p\geq0$.
\begin{enumerate}[label=\textup{(\arabic*)}]
  \item\ilb{item:gnerve-avoid-core-chains-avoidance} Let $(\CoreCh_k^{\mathrm{avoid}})_p$ be the set of pairs $(\mathbf B,E)$ with $\mathbf B=(B_0\boxin\cdots\boxin B_k)\in(\operatorname{BoxCh}_k)_p$ and $E\in\Past^+(\FlagR{n}\times\DSt{k}\times\Delta^p)$ satisfying~\lk{section*.2327}{Definition\nobreakspace 19.2.1\null \nobreakspace\textup{\textup  {(S-Box)}\null }} together with the \emph{uniform collar and avoidance condition}~\textup{(S-Esc-avoid)}: for every $0\leq m\leq k$ and every box chart $\phi\in(\Chart_k^{\mathrm{box}})_p$ lifting $\mathbf B$, writing $\widehat\phi(y,t,q)=(\operatorname{ext}_1(\phi)(y,q),t,q)$ (\lk{construction.17.1.18}{Construction\nobreakspace 17.1.18\null }), there exists $\varepsilon>0$ such that $D_{m+1}$ has two-sided normal collar width at least $\varepsilon$ in $\widehat\phi^*E|_{\Delta^{[m,k]}\times\Delta^p}$ (\lk{lemma.17.1.10}{Lemma\nobreakspace 17.1.10\null }) and $D_{m+1}$ avoids $\widehat\phi^*E$ with margin $\varepsilon$ over $\{e_m\}\times\Delta^p$ (\lk{definition.19.1.9}{Definition\nobreakspace 19.1.9\null }).
  \item\ilb{item:gnerve-avoid-core-chains-tame-avoidance-subcomplexes} Let $(\CoreCh_k^{\mathrm{avoid,tame}})_p\subseteq(\CoreCh_k^{\mathrm{avoid}})_p$ be the subset where $E\in\Past_{\mathrm{tame}}^+(\FlagR{n}\times\DSt{k}\times\Delta^p)$, and let $\CoreCh_k^{\mathrm{tame}}=\CoreCh_k\cap\CoreCh_k^{\mathrm{avoid,tame}}$ be the tame core chains satisfying~\textup{(S-Esc)}.
  \item\ilb{item:gnerve-avoid-core-chains-fixed-box-versions-avoidance-complexes} Write $\CoreCh_k^{\mathrm{fix,avoid}}$, $\CoreCh_k^{\mathrm{fix,avoid,tame}}$, and $\CoreCh_k^{\mathrm{fix,tame}}$ for the fixed-cube subsets where $\mathbf B=(D_1\boxin\cdots\boxin D_{k+1})$ is constant.
  For $d\geq0$, write $\CoreCh_k^{\mathrm{fix,avoid},d}$, $\CoreCh_k^{\mathrm{fix,avoid,tame},d}$, and $\CoreCh_k^{\mathrm{fix,tame},d}$ for the shifted subsets on $D_{d+1}\boxin\cdots\boxin D_{d+k+1}$.
\end{enumerate}
\end{definition}

\begin{lemma}[Chart independence and simplicial closure of the avoidance condition]
\label{lem:gnerve-avoid-chart-independence}
Let $n\geq1$ and $k,p\geq0$.
\begin{enumerate}[label=\textup{(\roman*)}]
  \item\ilb{item:gnerve-avoid-chart-independence-avoidance-chosen-box}
    Let $(\mathbf B,E)$ satisfy~\textup{(S-Box)}, let $0\leq m\leq k$, and let $\phi,\phi'\in(\Chart_k^{\mathrm{box}})_p$ lift $\mathbf B$.
    If the condition of~\textup{(S-Esc-avoid)} at $m$ holds for $\phi$ with some $\varepsilon>0$, then it holds for $\phi'$ with $\varepsilon/M$ for a constant $M\geq1$ depending only on $(\phi,\phi')$.
  \item\ilb{item:gnerve-avoid-chart-independence-simplicial-closure}
    The levelwise sets of \lk{definition.24.4.34}{Definition\nobreakspace 24.4.34\null } are closed under all external simplicial operators $\Delta^{p'}\to\Delta^p$, hence form simplicial sets.
\end{enumerate}
\end{lemma}
\begin{proof}[prf:gnerve-avoid-chart-independence]
\emph{Assertion~\lk{section*.2891}{\textup{{\textup  {(i)}}\null }}.}
Put $h=(\widehat{\phi'})^{-1}\circ\widehat\phi$, so that $\widehat\phi^*E=h^*(\widehat{\phi'}^*E)$.

\emph{Step~1: uniform bi-Lipschitz bounds for $h$.}
Both $\phi_i(-,q)$ and $\phi'_i(-,q)$ are strictly increasing and take the endpoint values of $B_r(q)$ at $\pm(r+1)$ ($0\leq r\leq k$) (\lk{section*.2075}{Construction\nobreakspace 17.1.15\null \nobreakspace\textup{{\textup  {(2)}}\null }}).
Hence $h_i(-,q)$ is an increasing PL homeomorphism of $\R$ fixing $\pm(r+1)$, and it equals $\id$ outside $[-(k+1),k+1]$ by the slope-$1$ extension formula (\lk{construction.17.1.18}{Construction\nobreakspace 17.1.18\null }).
On the compact set $[-(k+1),k+1]\times\Delta^p$, $h_i$ and its inverse are jointly PL, hence $M$-Lipschitz for a constant $M\geq1$ depending only on $(\phi,\phi')$.

\emph{Step~2: $h$ preserves skeleta.}
The map $h$ is a coordinatewise PL flag automorphism over $\Delta^p$ (\lk{lemma.17.1.19}{Lemma\nobreakspace 17.1.19\null }), so it preserves rows and relative spatial dimensions (\lk{proposition.13.5.3}{Proposition\nobreakspace 13.5.3\null }, \lk{lemma.13.5.4}{Lemma\nobreakspace 13.5.4\null }), giving $(\widehat{\phi'}^*E)^{\leq d}=h\bigl((\widehat\phi^*E)^{\leq d}\bigr)$ for $-1\leq d\leq n$.

\emph{Step~3: avoidance with margin $\varepsilon$ for $\phi$ gives avoidance with margin $\varepsilon/M$ for $\phi'$.}
Let $y=h(x)$ lie in $(\widehat{\phi'}^*E)^{\leq n-i}$ over $\{e_m\}\times\Delta^p$ with $\abs{y_i}\geq m+1-\varepsilon/M$ and $\abs{y_j}\leq m+1+\varepsilon/M$ for all $j>i$.
By Step~1, $\abs{x_i}\geq m+1-\varepsilon$ and $\abs{x_j}\leq m+1+\varepsilon$ for all $j>i$, and $x\in(\widehat\phi^*E)^{\leq n-i}$ by Step~2.
This contradicts avoidance with margin $\varepsilon$ for $\phi$ (\lk{definition.19.1.9}{Definition\nobreakspace 19.1.9\null }).

\emph{Step~4: a collar of width $\varepsilon$ for $\phi$ gives a collar of width $\varepsilon/M$ for $\phi'$.}
By \lk{lemma.17.1.10}{Lemma\nobreakspace 17.1.10\null }, a two-sided normal collar of width $\varepsilon$ means that $D_{m+1}$ is collared with width $\varepsilon$, that is, invariance under translation in each $x_j$ ($j\in J$) on every $W_{J,\varepsilon}^\epsilon(D_{m+1})$ (\lk{definition.17.1.6}{Definition\nobreakspace 17.1.6\null }).
By Step~1, the coordinatewise map $h^{-1}$ carries $W_{J,\varepsilon/M}^\epsilon(D_{m+1})$ into $W_{J,\varepsilon}^\epsilon(D_{m+1})$ and carries each pair of points differing only in $x_j$ to such a pair.
Hence $\widehat{\phi'}^*E$ is invariant under translation in each $x_j$ ($j\in J$) on $W_{J,\varepsilon/M}^\epsilon(D_{m+1})$, over $\Delta^{[m,k]}\times\Delta^p$, which is a two-sided normal collar of width $\varepsilon/M$ by \lk{lemma.17.1.10}{Lemma\nobreakspace 17.1.10\null }.

\emph{Assertion~\lk{section*.2892}{\textup{{\textup  {(ii)}}\null }}.}
Let $(\mathbf B,E)\in(\CoreCh_k^{\mathrm{avoid}})_p$ and let $\alpha\colon\Delta^{p'}\to\Delta^p$ be an affine simplicial operator.
Choose a box chart $\phi\in(\Chart_k^{\mathrm{box}})_p$ lifting $\mathbf B$ (\lk{lemma.17.1.26}{Lemma\nobreakspace 17.1.26\null }); then $\alpha^*\phi\in(\Chart_k^{\mathrm{box}})_{p'}$ lifts $\alpha^*\mathbf B$, and $\widehat{\alpha^*\phi}^*(\alpha^*E)=\alpha^*(\widehat\phi^*E)$.
For each $0\leq m\leq k$, let $\varepsilon>0$ witness~\textup{(S-Esc-avoid)} for $\phi$ at $m$.
By \lk{section*.1381}{Lemma\nobreakspace 13.3.3\null \nobreakspace\textup{{\textup  {(i)}}\null }}, the spatial fibre of $\alpha^*(\widehat\phi^*E)$ at $(t,q')$ is the fibre of $\widehat\phi^*E$ at $(t,\alpha(q'))$.
Applying \lk{lemma.17.1.11}{Lemma\nobreakspace 17.1.11\null } to the collars, and \lk{lemma.18.1.20}{Lemma\nobreakspace 18.1.20\null } to singletons of both bases for the relative skeleta, shows that both tests of~\textup{(S-Esc-avoid)} (\lk{definition.19.1.9}{Definition\nobreakspace 19.1.9\null }) persist for $\alpha^*(\widehat\phi^*E)$ with the same $\varepsilon>0$.
By \lk{section*.1552}{Theorem\nobreakspace 13.9.1\null \nobreakspace\textup{{\textup  {(iii)}}\null }} and \lk{lemma.17.1.30}{Lemma\nobreakspace 17.1.30\null }, $\alpha^*E$ is an escape family satisfying~\textup{(S-Box)} for $\alpha^*\mathbf B$.
Hence, by~\lk{section*.2891}{\textup{{\textup  {(i)}}\null }}, \textup{(S-Esc-avoid)} holds for every box chart lifting $\alpha^*\mathbf B$, so $(\alpha^*\mathbf B,\alpha^*E)\in(\CoreCh_k^{\mathrm{avoid}})_{p'}$.
Tameness is preserved by \lk{lemma.24.2.24}{Lemma\nobreakspace 24.2.24\null }, the intersection $\CoreCh_k^{\mathrm{tame}}=\CoreCh_k\cap\CoreCh_k^{\mathrm{avoid,tame}}$ is simplicial by \lk{lemma.19.2.2}{Lemma\nobreakspace 19.2.2\null }, and every constant cube chain, shifted or not, is unchanged by external pullback, so the tame and fixed-cube subsets are closed as well.
\end{proof}

\begin{remark}[Avoidance for the cube exhaustion]
\label{rem:gnerve-cube-exhaustion-avoidance}
The two requirements of~\textup{(S-Esc-avoid)} have different domains: the collar is required over the suffix $\Delta^{[m,k]}\times\Delta^p$, and the avoidance only over the vertex $\{e_m\}\times\Delta^p$.
For the data of \lk{lemma.24.4.33}{Lemma\nobreakspace 24.4.33\null }, where $m=0$, $B=D_R$, and $\varepsilon_*=1$, both requirements hold in cube coordinates throughout the exhaustion with $\varepsilon=\tfrac18R\eta$.
Indeed, $N_0(1)=\DSt{k}\times P$ and $\eta_0'=R\eta\leq\tfrac12\eta_0$ (\lk{definition.24.4.28}{Definition\nobreakspace 24.4.28\null }), and by \lk{section*.2881}{Proposition\nobreakspace 24.4.31\null \nobreakspace\textup{{\textup  {(i)}}\null }} the exhaustion agrees with $E\times[0,1]_s$ on $D_R^{+\varepsilon}$.
This set contains every face collar of $D_R$ of width $\varepsilon$, so translation invariance holds jointly over the whole suffix and all times (\lk{definition.17.1.4}{Definition\nobreakspace 17.1.4\null }, \lk{definition.17.1.6}{Definition\nobreakspace 17.1.6\null }).
At the vertex $e_0$, \lk{section*.2886}{Lemma\nobreakspace 24.4.33\null \nobreakspace\textup{{\textup  {(ii)}}\null }} gives avoidance with the same margin for every $s$.
The sets $\{e_0\}\times P\times\{s\}$ are polytopes in one row of the family of \lk{proposition.24.4.31}{Proposition\nobreakspace 24.4.31\null }, and their relative skeleta are the intersections with the row skeleta (\lk{lemma.18.1.20}{Lemma\nobreakspace 18.1.20\null }), so the exclusion holds jointly over $P\times[0,1]_s$.
For $P=\Delta^p$ at fixed $s$, if the exhausted family with its box chain satisfies~\textup{(S-Box)} and the chosen chart gives these coordinates with $R=1$, then \lk{section*.2891}{Lemma\nobreakspace 24.4.35\null \nobreakspace\textup{{\textup  {(i)}}\null }} transfers both bounds at $m=0$ to every lift, with a smaller margin for each lift.
The comparison of~\textup{(S-Esc-avoid)} with the vertex continuation condition~\lk{section*.2329}{Definition\nobreakspace 19.2.1\null \nobreakspace\textup{\textup  {(S-Esc)}\null }} is \lk{lemma.24.4.39}{Lemma\nobreakspace 24.4.39\null }.
\end{remark}

\begin{construction}[Projections on avoidance core chains]
\label{con:gnerve-avoid-projections}
Let $n,k\geq0$, and let the avoidance core-chain simplicial sets be as in \lk{definition.24.4.34}{Definition\nobreakspace 24.4.34\null } and \lk{lemma.24.4.35}{Lemma\nobreakspace 24.4.35\null }.
For $n=0$, take the unique maps between terminal models, also for every shift (\lk{definition.13.6.4}{Definition\nobreakspace 13.6.4\null }, \lk{section*.2715}{Convention\nobreakspace 24.2.7\null \nobreakspace\textup{{\textup  {(1)}}\null }}, \lk{definition.17.1.21}{Definition\nobreakspace 17.1.21\null }, \lk{definition.17.1.20}{Definition\nobreakspace 17.1.20\null }, \lk{construction.17.3.25}{Construction\nobreakspace 17.3.25\null }, \lk{lemma.17.3.26}{Lemma\nobreakspace 17.3.26\null }).

Suppose $n\geq1$, and write $C=\CoreCh_k^{\mathrm{avoid}}$ and $C'=\CoreCh_k^{\mathrm{avoid,tame}}$, which are simplicial sets by \lk{section*.2892}{Lemma\nobreakspace 24.4.35\null \nobreakspace\textup{{\textup  {(ii)}}\null }}.
Forgetting the boxes gives simplicial maps
\begin{equations*}[rL]
  \pi_{\mathrm{Esc},k}^{\mathrm{avoid}}\colon C&\longrightarrow\Past^+(\FlagR{n}\times\DSt{k}\times\Delta^\bullet),\\
  \pi_{\mathrm{Esc},k}^{\mathrm{avoid,tame}}\colon C'&\longrightarrow\Past_{\mathrm{tame}}^+(\FlagR{n}\times\DSt{k}\times\Delta^\bullet).
\end{equations*}
Indeed, the second coordinate belongs to the indicated set by definition, and each external operator pulls it back along the same row-preserving affine map on both sides (\lk{section*.1552}{Theorem\nobreakspace 13.9.1\null \nobreakspace\textup{{\textup  {(iii)}}\null }}, \lk{section*.2745}{Lemma\nobreakspace 24.2.24\null \nobreakspace\textup{{\textup  {(ii)}}\null }}).
We use the same symbols for the realizations.

For $(\mathbf B,E)\in C_p$ and $0\leq m\leq k$, put
\[
  A^{(m)}=E\|_{B_m\times\Delta^{[m,k]}},
  \qquad
  X_m=\bigl((B_0\boxin\cdots\boxin B_m),A^{(m)}\bigr)\in(\sNest_{k-m,m})_p,
\]
where the membership holds by \lk{section*.2327}{Definition\nobreakspace 19.2.1\null \nobreakspace\textup{\textup  {(S-Box)}\null }}.
These assignments commute with external operators and satisfy
\[
  d_0X_m=d_{\mathrm{last}}X_{m+1}\qquad(0\leq m<k).
\]
Indeed, both sides retain $B_0,\ldots,B_m$ and restrict $E$ to $B_m$ over $\Delta^{[m+1,k]}$, refining by the faces of $B_m$ (\lk{notation.17.1.16}{Notation\nobreakspace 17.1.16\null }, \lk{lemma.17.1.30}{Lemma\nobreakspace 17.1.30\null }).
The earlier refinement by the faces of $B_{m+1}$ on the right contributes no cut, since $B_m(q)\subseteq\operatorname{int}(B_{m+1}(q))$ for every $q$.
Under an external pullback, each open face of the moving box pulls back to the corresponding open face, since the endpoint functions are pulled back.
Thus both calculations take the same component pullback on each source row and each open face, including the interior (\lk{definition.13.3.2}{Definition\nobreakspace 13.3.2\null }, \lk{section*.1381}{Lemma\nobreakspace 13.3.3\null \nobreakspace\textup{{\textup  {(i)}}\null }}).

For $(\alpha,\beta)\in(\mathrm{St}_k^{\mathrm{semi}})_{a,b}$, put $m=\beta(b)\leq\alpha(0)$ (\lk{construction.7.1.34}{Construction\nobreakspace 7.1.34\null }).
Evaluate by applying to $X_m$ the directed operator $j\mapsto\alpha(j)-m$ and the nesting injection $[b]\to[m]$ given by $\beta$.
This gives a simplicial map $C\to\sNest_{a,b}$ by \lk{lemma.17.1.30}{Lemma\nobreakspace 17.1.30\null }, with the formula of \lk{construction.19.2.3}{Construction\nobreakspace 19.2.3\null }, since the directed map followed by the suffix inclusion is $\alpha$ and the last retained box is $B_m$.
Every index $r$ with $\beta(b)\leq r\leq\alpha(0)$ may be used in place of $m$, with $\alpha-r\colon[a]\to[k-r]$ and $\beta\colon[b]\hookrightarrow[r]$.
Indeed, consecutive choices agree by the displayed face identity, pulled back to the pair on their overlap (\lk{lemma.7.1.35}{Lemma\nobreakspace 7.1.35\null }).
Precomposition in either variable keeps the pair in the same representable piece, so functoriality there gives naturality of the evaluations.
For $k=0$, there is only one piece and no overlap condition.

Realizing the evaluations and taking their adjoint gives the first arrow in
\[
  \abs{C}\longrightarrow\Map_{\Fun(\Delta^{\op}\times\Delta_{\inj}^{\op},\Spa)}\bigl(\mathrm{St}_k^{\mathrm{semi}},\abs{\sNest}\bigr)\xleftarrow{\;\simeq\;}\Stair(\NestR{n})_k.
\]
Define $\pi_{\mathrm{Stair},k}^{\mathrm{avoid}}$ by composing in spaces with the inverse of the second arrow, which is that of \lk{lemma.17.3.26}{Lemma\nobreakspace 17.3.26\null }, as in \lk{section*.2335}{Construction\nobreakspace 19.2.5\null \nobreakspace\textup{{\textup  {(2)}}\null }}.
Define $\pi_{\mathrm{Stair},k}^{\mathrm{avoid,tame}}$ by precomposing with $\abs{C'}\to\abs{C}$.
Along the inclusion of \lk{lemma.24.4.38}{Lemma\nobreakspace 24.4.38\null }, the same evaluations give the projection of \lk{construction.19.2.5}{Construction\nobreakspace 19.2.5\null }.

For each $d\geq0$, define the simplicial map
\[
  \pi_{\mathrm{Stair},k}^{\mathrm{fix,avoid}}\colon\CoreCh_k^{\mathrm{fix,avoid},d}\longrightarrow\mathrm{St}_k^{\mathrm{fix},d},
  \qquad
  E\longmapsto\bigl(E\|_{D_{d+m+1}\times\Delta^{[m,k]}}\bigr)_{m=0}^k,
\]
and denote its restriction to $\CoreCh_k^{\mathrm{fix,avoid,tame},d}$ by $\pi_{\mathrm{Stair},k}^{\mathrm{fix,avoid,tame}}$.
To see that it is well defined, put $B_m=D_{d+m+1}$; retaining only the last box of $X_m$ gives $((B_m),A^{(m)})\in(\sNest_{k-m,0})_p$ (\lk{lemma.17.1.30}{Lemma\nobreakspace 17.1.30\null }).
The increasing affine dilation by $d+m+1$ lifts this singleton (\lk{section*.2075}{Construction\nobreakspace 17.1.15\null \nobreakspace\textup{{\textup  {(2)}}\null }}), so \lk{lemma.17.1.22}{Lemma\nobreakspace 17.1.22\null } and \lk{definition.17.1.20}{Definition\nobreakspace 17.1.20\null } give normality on $B_m$ in the sense of \lk{definition.17.1.5}{Definition\nobreakspace 17.1.5\null }.
For $m>0$, \lk{section*.2088}{Lemma\nobreakspace 17.1.29\null \nobreakspace\textup{{\textup  {(i)}}\null }} applied to $X_m$ gives uniform fibrewise collars of all earlier cubes, with their inflations inside $\operatorname{int}(B_m)$.
Since the cubes are constant, these are collars over the whole base by \lk{lemma.17.1.11}{Lemma\nobreakspace 17.1.11\null }.
The face identity and the external naturality above now give exactly the tuple relations and the simpliciality of \lk{definition.19.2.6}{Definition\nobreakspace 19.2.6\null }.
At $d=0$, adjoining the fixed boxes to the tuple recovers the $X_m$, so after realization the comparison of \lk{lemma.17.3.26}{Lemma\nobreakspace 17.3.26\null } identifies these maps with the restrictions of the general staircase projections.
\end{construction}

\begin{lemma}[Strict core chains satisfy the avoidance condition]
\label{lem:gnerve-strict-satisfies-avoidance}
For all $n\geq1$ and $k\geq0$, we have $\CoreCh_k\subseteq\CoreCh_k^{\mathrm{avoid}}$, so the simplicial sets of \lk{definition.24.4.34}{Definition\nobreakspace 24.4.34\null } form the inclusion square
\[
  \dg{203}{187.01776pt}{28.99065pt}{28.99065pt}
\]
\end{lemma}
\begin{proof}[prf:gnerve-strict-satisfies-avoidance]
Fix $(\mathbf B,E)\in(\CoreCh_k)_p$, a chart $\phi\in(\Chart_k^{\mathrm{box}})_p$ lifting $\mathbf B$, and $0\leq m\leq k$.
Put $M=m+1$, $X=\Delta^{[m,k]}\times\Delta^p$, and $Q=\{e_m\}\times\Delta^p$.
Write $h_i=\operatorname{ext}_1(\phi)_i$ and $H=\widehat\phi^*E$, as in \lk{section*.2888}{Definition\nobreakspace 24.4.34\null \nobreakspace\textup{{\textup  {(1)}}\null }}.
By \lk{lemma.17.1.19}{Lemma\nobreakspace 17.1.19\null }, adjoining the unchanged directed coordinate gives a PL flag automorphism over $\DSt{k}\times\Delta^p$.
Thus $H$ is an escape family by \lk{lemma.18.1.15}{Lemma\nobreakspace 18.1.15\null }, applied to the escape family $E$ of \lk{definition.19.2.1}{Definition\nobreakspace 19.2.1\null }.

\emph{The collar.}
The inclusion of the suffix sends row $j$ of $\DSt{k-m}$ into row $m+j$ of $\DSt{k}$, so $H|_X$ is flagged-stratified by \lk{definition.13.6.4}{Definition\nobreakspace 13.6.4\null } and \lk{section*.1550}{Theorem\nobreakspace 13.9.1\null \nobreakspace\textup{{\textup  {(i)}}\null }}.
Since $\widehat\phi$ fixes the base, $H|_X=(\widehat\phi|_X)^*(E|_X)$ by \lk{section*.1381}{Lemma\nobreakspace 13.3.3\null \nobreakspace\textup{{\textup  {(i)}}\null }}.
By \lk{section*.2328}{Definition\nobreakspace 19.2.1\null \nobreakspace\textup{\textup  {(S-Col)}\null }}, $B_m$ is fibrewise collared in $E|_X$.
Applying \lk{section*.2086}{Lemma\nobreakspace 17.1.28\null \nobreakspace\textup{{\textup  {(ii)}}\null }} with $(a,b,r)=(k-m,k,m)$ gives $D_M$ a two-sided normal collar of some width $\eta_1>0$ in $H|_X$ (\lk{lemma.17.1.10}{Lemma\nobreakspace 17.1.10\null }).

\emph{The vertex continuation.}
At the vertex, put $F_m=E\|_{B_m\times\{e_m\}}$, with the face refinement of \lk{notation.17.1.16}{Notation\nobreakspace 17.1.16\null }.
Restricting the nested family of \lk{section*.2327}{Definition\nobreakspace 19.2.1\null \nobreakspace\textup{\textup  {(S-Box)}\null }} along $[0]\to[k-m]$, $0\mapsto0$, gives
\[
  \bigl((B_0\boxin\cdots\boxin B_m),F_m\bigr)\in(\sNest_{0,m})_p
\]
by \lk{lemma.17.1.30}{Lemma\nobreakspace 17.1.30\null }.
Indeed, the faces of $B_m(q)$ are independent of the directed coordinate, so on each face both restrictions take the same connected components by \lk{section*.1381}{Lemma\nobreakspace 13.3.3\null \nobreakspace\textup{{\textup  {(i)}}\null }}.
By \lk{section*.2329}{Definition\nobreakspace 19.2.1\null \nobreakspace\textup{\textup  {(S-Esc)}\null }}, $E|_Q=\operatorname{ext}(F_m)$.
Write $B_m(q)=\prod_i[\ell_{i,m}^-(q),\ell_{i,m}^+(q)]$.
By \lk{section*.2092}{Lemma\nobreakspace 17.1.33\null \nobreakspace\textup{{\textup  {(i)}}\null }} with $(a,b)=(0,m)$, there is a $\delta>0$ such that, for every $q$ and $i$, this continuation is invariant under translation in $x_i$ separately on
\[
  \{x_i>\ell_{i,m}^+(q)-\delta\}
  \qquad\text{and}\qquad
  \{x_i<\ell_{i,m}^-(q)+\delta\}
\]
over $(e_m,q)$.

\emph{Transfer of the ends.}
Each $h_i(-,q)$ is strictly increasing, and $h_i(\pm M,q)=\ell_{i,m}^\pm(q)$, by \lk{section*.2075}{Construction\nobreakspace 17.1.15\null \nobreakspace\textup{{\textup  {(2)}}\null }} and \lk{construction.17.1.18}{Construction\nobreakspace 17.1.18\null }.
By uniform continuity of the finitely many $h_i$ on $[-M,M]\times\Delta^p$, choose $0<\eta<\min\{\eta_1,\tfrac14\}$ such that, for all $i$ and $q$,
\[
  h_i(M-\eta,q)>\ell_{i,m}^+(q)-\delta,
  \qquad
  h_i(-M+\eta,q)<\ell_{i,m}^-(q)+\delta.
\]
Put $R=M-\eta>0$.
Over $(e_m,q)$, the chart sends every coordinate segment in the direction $y_i$ with $y_i>R$ into the first end, and every such segment with $y_i<-R$ into the second.
It changes no other coordinate along the segment, so the image lies in a single stratum of $E|_Q$.
The segment is connected, hence lies in one member of $G=H|_Q=(\widehat\phi|_Q)^*(E|_Q)$ by \lk{definition.13.2.9}{Definition\nobreakspace 13.2.9\null } and \lk{section*.1381}{Lemma\nobreakspace 13.3.3\null \nobreakspace\textup{{\textup  {(i)}}\null }}.

\emph{Avoidance.}
Since $Q$ is a parameter polytope in $\Row_m^k\times\Delta^p$, \lk{lemma.18.1.20}{Lemma\nobreakspace 18.1.20\null } applied to $H$ shows that $G$ is flagged-stratified with $G^{\leq d}=H_Q^{\leq d}$ for $0\leq d\leq n$.
Thus $G$ is a compact pasting family with end radius $R$ (\lk{definition.13.6.2}{Definition\nobreakspace 13.6.2\null }).
For each $1\leq i\leq n$, \lk{section*.1514}{Lemma\nobreakspace 13.6.10\null \nobreakspace\textup{{\textup  {(i)}}\null }} with threshold $0$ and $J=\{i\}$ gives
\[
  (y,e_m,q)\in H_Q^{\leq n-i}
  \quad\Longrightarrow\quad
  \abs{y_i}\leq R<M-\tfrac12\eta.
\]
This excludes the entire forbidden region of \lk{definition.19.1.9}{Definition\nobreakspace 19.1.9\null } with margin $\tfrac12\eta$, whatever the later coordinates.
The collar on $X$ also has width at least $\tfrac12\eta$, by \lk{lemma.17.1.9}{Lemma\nobreakspace 17.1.9\null } with both boxes equal to $D_M$ and $r=0$.
Thus~\textup{(S-Esc-avoid)} holds for every $m$ and every lift, and~\textup{(S-Box)} holds already.
The other inclusions follow from the intersection in \lk{section*.2889}{Definition\nobreakspace 24.4.34\null \nobreakspace\textup{{\textup  {(2)}}\null }}.
All four maps preserve the underlying pair and commute with external pullback (\lk{definition.19.2.1}{Definition\nobreakspace 19.2.1\null }, \lk{section*.2892}{Lemma\nobreakspace 24.4.35\null \nobreakspace\textup{{\textup  {(ii)}}\null }}), so the square commutes.
\end{proof}

\begin{lemma}[Comparison with vertex continuations]
\label{lem:gnerve-vertex-continuation-comparison}
For $n\geq1$, under \lk{section*.2327}{Definition\nobreakspace 19.2.1\null \nobreakspace\textup{\textup  {(S-Box)}\null }} and \lk{section*.2328}{Definition\nobreakspace 19.2.1\null \nobreakspace\textup{\textup  {(S-Col)}\null }}, condition~\lk{section*.2329}{Definition\nobreakspace 19.2.1\null \nobreakspace\textup{\textup  {(S-Esc)}\null }} implies condition~\textup{(S-Esc-avoid)} of \lk{section*.2888}{Definition\nobreakspace 24.4.34\null \nobreakspace\textup{{\textup  {(1)}}\null }}.
The converse can fail, even for a tame compact pasting family.
\end{lemma}
\begin{proof}[prf:gnerve-vertex-continuation-comparison]
With all three conditions, the pair is a core chain (\lk{definition.19.2.1}{Definition\nobreakspace 19.2.1\null }), so the implication is \lk{lemma.24.4.38}{Lemma\nobreakspace 24.4.38\null }.

For the converse, take $n=2$, $k=p=0$, and $B_0=D_1$.
Let $F$ be the fibre at $w=0$ of the family $E_2$ of \lk{definition.24.4.2}{Definition\nobreakspace 24.4.2\null }, that is, the partition of $\R^2$ into the sets $\{z_1<f_2(z_2)\}$, $\{z_1=f_2(z_2)\}$, and $\{z_1>f_2(z_2)\}$, where $f_2(u)=\min\{2,\max\{0,u-4\}\}$.
The PL flag homeomorphism $z\mapsto(z_1-f_2(z_2),z_2)$ (\lk{definition.13.2.3}{Definition\nobreakspace 13.2.3\null }) pulls the constant split of $\R^2$ along $z_1=0$ back to $F$, so $F$ is an escape family (\lk{lemma.18.1.15}{Lemma\nobreakspace 18.1.15\null }).
Since $0\leq f_2\leq2$, each half-plane $\{\epsilon z_1>6\}$ lies in one piece of $F$, and since $f_2$ is constant on $(-\infty,4]$ and on $[6,\infty)$, translation in $z_2$ preserves the pieces on each half-plane $\{\epsilon z_2>6\}$.
Hence $6$ is an end radius of $F$, so $F\in\Past(\FlagR{2})$ (\lk{definition.13.6.2}{Definition\nobreakspace 13.6.2\null }), and $F$ is tame by \lk{corollary.24.1.15}{Corollary\nobreakspace 24.1.15\null }.

On $D_2$, $F$ is the straight split along $z_1=0$, since $f_2(u)=0$ for $u\leq4$.
Hence $D_1$ is collared in $F$ with width $\tfrac18$ (\lk{definition.17.1.6}{Definition\nobreakspace 17.1.6\null }): moving one coordinate of a point of a face collar of width $\tfrac18$ within that collar either leaves $z_1$ unchanged or keeps it strictly on one side of zero.
This gives~\textup{(S-Col)}, and the face-refined restriction $F\|_{D_1}$ is normal by \lk{section*.2064}{Lemma\nobreakspace 17.1.10\null \nobreakspace\textup{{\textup  {(i)}}\null }}.
There are no inner cubes, so the identity chart gives~\textup{(S-Box)} (\lk{definition.17.1.20}{Definition\nobreakspace 17.1.20\null }, \lk{definition.17.1.21}{Definition\nobreakspace 17.1.21\null }).
For $\abs{z_2}\leq\tfrac98$, the relative $1$-skeleton of $F$ is the line $z_1=0$, and the relative $0$-skeleton of $F$ is empty.
Thus $D_1$ avoids $F$ with margin $\tfrac18$ in the identity chart (\lk{definition.19.1.9}{Definition\nobreakspace 19.1.9\null }), and \lk{section*.2891}{Lemma\nobreakspace 24.4.35\null \nobreakspace\textup{{\textup  {(i)}}\null }} gives~\textup{(S-Esc-avoid)} for every lift.

The straight split of $\R^2$ along $z_1=0$ has end radius $\tfrac12$ and the same face-refined restriction to $D_1$, so it is the outward continuation $\operatorname{ext}(F\|_{D_1})$ by \lk{section*.2071}{Lemma\nobreakspace 17.1.14\null \nobreakspace\textup{{\textup  {(i)}}\null }} and \lk{construction.17.1.32}{Construction\nobreakspace 17.1.32\null }.
It puts $(0,0)$ and $(0,5)$ into one piece, whereas they lie in different pieces of $F$, since $f_2(0)=0$ and $f_2(5)=1$.
Hence~\lk{section*.2329}{Definition\nobreakspace 19.2.1\null \nobreakspace\textup{\textup  {(S-Esc)}\null }} fails for $(D_1,F)$.
\end{proof}

\begin{construction}[Tame core-chain section]
\label{con:gnerve-tame-section}
Let $n\geq1$, $d\geq0$, $k\geq0$, $\eta_0\in(0,1/4)$, and $p\geq0$, let $\mathbf A=(A^{(0)},\ldots,A^{(k)})\in(\mathrm{St}_{k,\eta_0}^{\mathrm{fix},d})_p$ (\lk{definition.19.3.4}{Definition\nobreakspace 19.3.4\null }), and put $R=d+1$ and $\eta=\min\{\tfrac{1}{16},\tfrac{\eta_0}{2R}\}$.
Define $\operatorname{Sec}_{k,\eta_0}^{\mathrm{tame}}(\mathbf A)$, simultaneously for all $d\geq0$, by the following recursion on $k$ (\lk{lemma.24.4.42}{Lemma\nobreakspace 24.4.42\null } verifies inductively that case~\lk{section*.2862}{Definition\nobreakspace 24.4.23\null \nobreakspace\textup{{\textup  {(3)}}\null }\nobreakspace\textup{{\textup  {(a)}}\null }} applies at every step).
\begin{enumerate}[label=\textup{(\arabic*)}]
  \item\ilb{item:gnerve-tame-section-core-chain-degree-zero} For $k=0$, put $\operatorname{Sec}_{0,\eta_0}^{\mathrm{tame}}(A^{(0)})=\operatorname{ext}(A^{(0)})$.
  \item\ilb{item:gnerve-tame-section-inductive-core-chain} For $k\geq1$, let $E_{\mathrm{suf}}=\operatorname{Sec}_{k-1,\eta_0}^{\mathrm{tame}}(A^{(1)},\ldots,A^{(k)})$, formed at $d+1$, and put
  \[
    \operatorname{Sec}_{k,\eta_0}^{\mathrm{tame}}(\mathbf A)=\operatorname{Ramp}_{\mathrm{tame}}\bigl(A^{(0)},\,E_{\mathrm{suf}},\,\mu\equiv1;\,R,\eta\bigr)
  \]
  in case~\lk{section*.2862}{Definition\nobreakspace 24.4.23\null \nobreakspace\textup{{\textup  {(3)}}\null }\nobreakspace\textup{{\textup  {(a)}}\null }}.
\end{enumerate}
\end{construction}

\begin{lemma}[Radii of the tame core-chain section]
\label{lem:gnerve-tame-section-radii}
For every $n\geq1$, $d\geq0$, and $\eta_0\in(0,1/4)$, putting $R=d+1$ and $\eta=\min\{\tfrac{1}{16},\tfrac{\eta_0}{2R}\}\in(0,\tfrac18)$, we have $R\eta\leq\tfrac12\eta_0$ and, in $\R^n$,
\[
  D_{R(1+\frac34\eta)}\subseteq D_{d+1+\frac38\eta_0}\subsetneq D_{d+1+\eta_0}\subsetneq D_{d+2}.
\]
\end{lemma}
\begin{proof}[prf:gnerve-tame-section-radii]
Since $\eta\leq\eta_0/(2R)$, we have $R\eta\leq\tfrac12\eta_0$, so $R(1+\tfrac34\eta)=d+1+\tfrac34R\eta\leq d+1+\tfrac38\eta_0<d+1+\eta_0<d+2$, and cubes in $\R^n$ of different radii differ, since $n\geq1$.
\end{proof}

\begin{lemma}[The tame core-chain section is a simplicial section over staircases of uniform collar width]
\label{lem:gnerve-tame-section}
Let $n\geq1$, $d,k\geq0$, and $\eta_0\in(0,1/4)$.
The recursion of \lk{construction.24.4.40}{Construction\nobreakspace 24.4.40\null } is well defined and gives a map of simplicial sets
\[
  \operatorname{Sec}_{k,\eta_0}^{\mathrm{tame}}\colon\mathrm{St}_{k,\eta_0}^{\mathrm{fix},d}\longrightarrow\CoreCh_k^{\mathrm{fix,tame},d}
\]
(\lk{definition.19.3.4}{Definition\nobreakspace 19.3.4\null }, \lk{section*.2890}{Definition\nobreakspace 24.4.34\null \nobreakspace\textup{{\textup  {(3)}}\null }}) whose composite with the projection of \lk{construction.19.2.7}{Construction\nobreakspace 19.2.7\null } is the inclusion,
\[
  \pi_{\mathrm{Stair},k}^{\mathrm{fix}}\circ\operatorname{Sec}_{k,\eta_0}^{\mathrm{tame}}=\bigl(\mathrm{St}_{k,\eta_0}^{\mathrm{fix},d}\hookrightarrow\mathrm{St}_k^{\mathrm{fix},d}\bigr).
\]
\end{lemma}
\begin{proof}[prf:gnerve-tame-section]
Fix a $p$-simplex $\mathbf A=(A^{(0)},\ldots,A^{(k)})$ of $\mathrm{St}_{k,\eta_0}^{\mathrm{fix},d}$.
Put $P=\Delta^p$, $X_m=\Delta_{\mathrm{st}}^{[m,k]}\times P$, $R=d+1$, and $B_m=D_{R+m}$ for $0\leq m\leq k$.
We write $E|_{X_m}$ for restriction in the base, leaving all spatial coordinates free.

An external simplicial operator acts by an affine map of parameter simplices.
This base change and the inclusions of directed faces are row-preserving PL maps (\lk{definition.13.3.1}{Definition\nobreakspace 13.3.1\null }).
They preserve normality and the prescribed outer widths by \lk{section*.1553}{Theorem\nobreakspace 13.9.1\null \nobreakspace\textup{{\textup  {(iv)}}\null }} and \lk{section*.1537}{Lemma\nobreakspace 13.8.10\null \nobreakspace\textup{{\textup  {(i)}}\null }}, after scaling $B_m$ to $D_1$, where the width is $\eta_0/(R+m)\in(0,1)$.
They preserve the inner collars too, since each coordinate segment testing a collar maps into one piece and, being connected over a single base point, lies in one piece of the pullback (\lk{section*.2057}{Lemma\nobreakspace 17.1.7\null \nobreakspace\textup{{\textup  {(i)}}\null }}, \lk{definition.13.3.2}{Definition\nobreakspace 13.3.2\null }).
Face-refined box restriction commutes with these maps, by \lk{section*.1384}{Lemma\nobreakspace 13.3.3\null \nobreakspace\textup{{\textup  {(iv)}}\null }} applied to the inclusion of each open face, including the interior (\lk{definition.17.1.4}{Definition\nobreakspace 17.1.4\null }).
Thus external operators also preserve the successive face equations, so the domain is a simplicial subset.
Outward continuation commutes with these base changes as well.
Indeed, \lk{construction.17.1.12}{Construction\nobreakspace 17.1.12\null } and \lk{construction.13.8.12}{Construction\nobreakspace 13.8.12\null } use only spatial pullbacks of the interior with the same normalized width on both bases, these commute with base change by the same formula, and \lk{section*.2068}{Lemma\nobreakspace 17.1.13\null \nobreakspace\textup{{\textup  {(i)}}\null }} permits this choice of width.

We record how to check the target.
For each $m$, the pair $((B_0\boxin\cdots\boxin B_m),A^{(m)})$ belongs to $(\sNest_{k-m,m})_p$.
Indeed, for the single box $B_m$, the chart $y\mapsto(R+m)y$ pulls the family back to a normal family on $D_1$ (\lk{definition.19.2.6}{Definition\nobreakspace 19.2.6\null }, \lk{definition.17.1.5}{Definition\nobreakspace 17.1.5\null }, \lk{construction.17.1.15}{Construction\nobreakspace 17.1.15\null }, \lk{definition.17.1.20}{Definition\nobreakspace 17.1.20\null }, \lk{definition.17.1.21}{Definition\nobreakspace 17.1.21\null }).
For $r<m$, we have $R+r+\eta_0<R+m$, and $B_r$ is collared in $A^{(m)}$ with width $\eta_0$ by \lk{section*.2345}{Definition\nobreakspace 19.3.4\null \nobreakspace\textup{{\textup  {(1)}}\null }}.
These collars hold fibrewise by \lk{lemma.17.1.11}{Lemma\nobreakspace 17.1.11\null }, so \lk{section*.2088}{Lemma\nobreakspace 17.1.29\null \nobreakspace\textup{{\textup  {(i)}}\null }} gives the assertion for the whole prefix.
Consequently, for a tame escape family $W$ over $X_0$, it suffices to check, for every $m$, that
\[
  (W|_{X_m})\|_{B_m}=A^{(m)},
  \qquad
  B_m\text{ is fibrewise collared in }W|_{X_m},
  \qquad
  W|_{\{e_m\}\times P}=\operatorname{ext}\bigl(A^{(m)}|_{\{e_m\}\times P}\bigr).
\]
Indeed, these give the three conditions of \lk{definition.19.2.1}{Definition\nobreakspace 19.2.1\null }, by commutation with vertex restriction and agreement of the continuations for constant boxes (\lk{construction.17.1.32}{Construction\nobreakspace 17.1.32\null }).
Then \lk{lemma.24.4.38}{Lemma\nobreakspace 24.4.38\null } applies to this core chain in dimension $n\geq1$, so tameness gives membership in the required shifted subset (\lk{definition.24.4.34}{Definition\nobreakspace 24.4.34\null }), and the first equations compute the projection.

We induct on $k$, simultaneously for all shifts $d$ and all $p$.
Write $F=\operatorname{ext}(A^{(0)})$.
By \lk{section*.2346}{Definition\nobreakspace 19.3.4\null \nobreakspace\textup{{\textup  {(2)}}\null }} and \lk{section*.2072}{Lemma\nobreakspace 17.1.14\null \nobreakspace\textup{{\textup  {(ii)}}\null }}, $F\in\Past(\FlagR{n}\times X_0)$, and $F$ is invariant under translation in $x_i$ on each signed end $\{\epsilon x_i>R-\eta_0\}$, for $1\leq i\leq n$ and $\epsilon=\pm1$.
In particular, $B_0$ is fibrewise collared in $F$ with width $\eta_0$, since every segment testing a face collar lies in the corresponding signed end.
Also $F\|_{B_0}=A^{(0)}$ by \lk{section*.2068}{Lemma\nobreakspace 17.1.13\null \nobreakspace\textup{{\textup  {(i)}}\null }}.
For $k=0$, the output is $F$, which is tame by \lk{corollary.24.1.15}{Corollary\nobreakspace 24.1.15\null }.
The only vertex is the entire directed base, so all three checks hold, and simpliciality follows from base change for continuation.

Let $k\geq1$.
The suffix $(A^{(1)},\ldots,A^{(k)})$ satisfies \lk{definition.19.3.4}{Definition\nobreakspace 19.3.4\null } at shift $d+1$, since it drops $B_0$ from the required inner cubes and retains all the other collars and successive face equations.
By induction, its section $E_{\mathrm{suf}}$ is a tame core chain over $X_1$ with
\[
  E_{\mathrm{suf}}\|_{B_1}=A^{(1)},
  \qquad
  A^{(1)}\|_{B_0}=d_0A^{(0)}.
\]
The first equation is the first entry of \lk{construction.19.2.7}{Construction\nobreakspace 19.2.7\null } for the suffix.
The second, and the width $\eta_0$ of $B_0$ in $A^{(1)}$, come from the original tuple (\lk{section*.2347}{Definition\nobreakspace 19.3.4\null \nobreakspace\textup{{\textup  {(3)}}\null }}, \lk{section*.2345}{Definition\nobreakspace 19.3.4\null \nobreakspace\textup{{\textup  {(1)}}\null }}).

Set $\eta=\min\{\tfrac{1}{16},\tfrac{\eta_0}{2R}\}$ and $b=R(1+\tfrac34\eta)$.
By \lk{lemma.24.4.41}{Lemma\nobreakspace 24.4.41\null }, $b-R\leq\tfrac38\eta_0<\eta_0$ and $D_b\subset\operatorname{int}(B_1)$.
Thus, on $D_b\times X_1$, the ordinary restrictions of $E_{\mathrm{suf}}$ and $A^{(1)}$ agree, since the refinement at $B_1$ leaves its interior unchanged (\lk{section*.1381}{Lemma\nobreakspace 13.3.3\null \nobreakspace\textup{{\textup  {(i)}}\null }}).
On $\operatorname{int}(B_0)\times X_1$, the second equation gives agreement of $A^{(1)}$ and $F|_{X_1}$ by the same interior argument.

To extend this last agreement to $D_b\times X_1$, let $c$ clamp the spatial coordinates to $D_{R-\eta_0/2}$ and fix the base.
For $x\in D_b$, let $J=\{i:\abs{x_i}>R-\tfrac12\eta_0\}$.
If $J$ is empty, the point is fixed.
Otherwise, take $\epsilon_j=\operatorname{sgn}(x_j)$ for $j\in J$.
Changing the coordinates in $J$ one at a time to their clamped values stays in $W_{J,\eta_0}^{\epsilon}(B_0)\cap D_b$, since each changed coordinate stays within $\max\{\tfrac12\eta_0,b-R\}<\eta_0$ of its signed endpoint and the coordinates outside $J$ are strictly interior.
The path stays in one piece of $A^{(1)}$ by \lk{section*.2065}{Lemma\nobreakspace 17.1.10\null \nobreakspace\textup{{\textup  {(ii)}}\null }}, applied to $B_0$ in the normal family on $B_1$, where $R+\eta_0<R+1$.
It stays in one piece of $F|_{X_1}$ by the signed end invariance.

For either partition restricted to $D_b\times X_1$, each point therefore lies in the same piece as its clamp.
The image under $c$ of a piece is connected and lies in that piece in the open cube, hence in a single component there.
Conversely, two clamps in one interior component lie in one piece on $D_b\times X_1$ by connectedness (\lk{definition.13.2.9}{Definition\nobreakspace 13.2.9\null }).
Thus membership in a common piece is determined by the common interior partition, which proves $E_{\mathrm{suf}}=F|_{X_1}$ on $D_b\times X_1$.

Choose a tameness bound $\Lambda\geq0$ for $E_{\mathrm{suf}}$ (\lk{notation.24.1.13}{Notation\nobreakspace 24.1.13\null }, \lk{definition.24.1.12}{Definition\nobreakspace 24.1.12\null }).
Since $0<\eta_0<\tfrac14\leq\tfrac R4$ and $\mu(u,q)=1$ is PL with $u\leq\mu(u,q)\leq1$, the signed end invariance and the agreement just proved show that $(A^{(0)},\mu,E_{\mathrm{suf}})$ are tame ramp data in case~\lk{section*.2862}{Definition\nobreakspace 24.4.23\null \nobreakspace\textup{{\textup  {(3)}}\null }\nobreakspace\textup{{\textup  {(a)}}\null }} (\lk{definition.24.4.23}{Definition\nobreakspace 24.4.23\null }).
By \lk{proposition.24.4.26}{Proposition\nobreakspace 24.4.26\null }, the output $W=\operatorname{Sec}_{k,\eta_0}^{\mathrm{tame}}(\mathbf A)$ is a tame escape family.
It equals $F$ on $D_{R(1+\eta/8)}\times X_0$ and over $\{e_0\}\times P$ (\lk{section*.2868}{Proposition\nobreakspace 24.4.26\null \nobreakspace\textup{{\textup  {(ii)}}\null }}), so $B_0$ is collared in it with width $\tfrac18R\eta>0$.
This gives the three checks at $m=0$, by face refinement, \lk{lemma.17.1.11}{Lemma\nobreakspace 17.1.11\null }, and commutation of continuation with vertex restriction.
For $1\leq m\leq k$, we have $X_m\subseteq X_1$ and $W|_{X_1}=E_{\mathrm{suf}}$ (\lk{section*.2869}{Proposition\nobreakspace 24.4.26\null \nobreakspace\textup{{\textup  {(iii)}}\null }}).
Thus the box, collar, and vertex assertions at $m$ are those of the suffix at $m-1$, with the full prefix of boxes already checked above.
Finally, by induction, every external operator pulls the suffix section back to the section of the pulled-back suffix, and it fixes $\mu$, $R$, and $\eta$.
Applying \lk{lemma.24.4.27}{Lemma\nobreakspace 24.4.27\null } to its affine map $P'\to P$ proves strict commutation, including for degeneracies.
\end{proof}

\begin{definition}[Fibrewise deformation chains]
\label{def:gnerve-fibrewise-deformation}
Fix $n\geq1$, $d,k,\ell\geq0$, and $\eta_0\in(0,1/4)$.
Use either $\Past_{\mathrm{tame}}^+$ or $\Past^+$ throughout, with the corresponding fixed-cube avoidance core chains of \lk{definition.24.4.34}{Definition\nobreakspace 24.4.34\null }.
For $p\geq0$, put $I=[0,1]_s$, $P_p=\Delta^p\times I$, and $B_m=D_{d+m+1}$ for $0\leq m\leq k$.
Let $E$ and $E'$ be $p$-simplices of $\CoreCh_k^{\mathrm{fix,avoid,tame},d}$ in the first case, and of $\CoreCh_k^{\mathrm{fix,avoid},d}$ in the second, over the same staircase
\[
  \mathbf A=(A^{(0)},\ldots,A^{(k)})\in(\mathrm{St}_{k,\eta_0}^{\mathrm{fix},d})_p
\]
of \lk{definition.19.3.4}{Definition\nobreakspace 19.3.4\null }, that is, with the same image under the fixed-cube projection of \lk{construction.24.4.37}{Construction\nobreakspace 24.4.37\null }.

A \emph{fibrewise deformation chain of length $\ell$} over $\mathbf A$ from $E$ to $E'$ consists of $p$-simplices $E=E_0,\ldots,E_\ell=E'$ in this fibre and, for $1\leq j\leq\ell$, a family $H_j$ in the chosen set on $\FlagR{n}\times\DSt{k}\times P_p$ with
\[
  H_j|_{s=0}=E_{j-1},
  \qquad
  H_j|_{s=1}=E_j.
\]
For $\ell=0$, this requires $E=E'$ and supplies no homotopies.
For each $j$ and each $0\leq m\leq k$, we impose the following two conditions.

\emph{Fixed box restrictions.}
We require~\textup{(S-Box)} over $P_p$ with the prescribed face-refined restriction (\lk{section*.2327}{Definition\nobreakspace 19.2.1\null \nobreakspace\textup{\textup  {(S-Box)}\null }}, \lk{notation.17.1.16}{Notation\nobreakspace 17.1.16\null })
\[
  H_j\|_{B_m\times\Delta^{[m,k]}}=A^{(m)}\times I,
\]
where the right side is pulled back along the projection $P_p\to\Delta^p$.

\emph{Uniform collars and avoidance.}
We require~\textup{(S-Esc-avoid)} in the fixed coordinates over $P_p$: a single $\varepsilon_{j,m}>0$ is a two-sided normal collar width of $B_m$ in $H_j|_{\Delta^{[m,k]}\times P_p}$ and an avoidance margin of $B_m$ for $H_j$ over $\{e_m\}\times P_p$ (\lk{definition.17.1.6}{Definition\nobreakspace 17.1.6\null }, \lk{definition.19.1.9}{Definition\nobreakspace 19.1.9\null }).

Consider a collection of inputs $x=(E,E',\mathbf A)$ in all degrees that is closed under external simplicial pullback (\lk{definition.13.2.9}{Definition\nobreakspace 13.2.9\null }).
A choice of chains $H_1(x),\ldots,H_\ell(x)$ for all these inputs is \emph{natural} if, for every external simplicial operator $\alpha\colon\Delta^{p'}\to\Delta^p$, including degeneracies, and every $1\leq j\leq\ell$,
\[
  H_j(\alpha^*E,\alpha^*E',\alpha^*\mathbf A)=(\id_{\R^n\times\DSt{k}}\times\alpha\times\id_I)^*H_j(E,E',\mathbf A).
\]
The witnesses $\varepsilon_{j,m}$ may vary with the input.
In each assertion of \lk{lemma.24.4.44}{Lemma\nobreakspace 24.4.44\null }, existence of chains means existence of one natural choice, simultaneously for every $p$ and every admissible $E$ in that assertion, with $E'$ the indicated section evaluated at $\mathbf A$ and $\ell=2k+1$.
\end{definition}

\begin{lemma}[Fibrewise deformation onto the core-chain sections]
\label{lem:gnerve-tame-section-deformation}
Let $n\geq1$, $d,k,p\geq0$, and $\eta_0\in(0,1/4)$, and put $Q=\Delta^p$, $R_m=d+m+1$, and $S_m=\Delta^{[m,k]}$.
Use the fixed-cube avoidance projections of \lk{construction.24.4.37}{Construction\nobreakspace 24.4.37\null } at shift $d$ (\lk{definition.24.4.34}{Definition\nobreakspace 24.4.34\null }).
In both assertions, we require at each $0\leq m\leq k$ that, in the given coordinates, $D_{R_m}$ have two-sided normal collar width at least $\eta_0$ in $E|_{S_m\times Q}$ and avoid $E$ with margin $\eta_0$ over $\{e_m\}\times Q$ (\lk{definition.17.1.6}{Definition\nobreakspace 17.1.6\null }, \lk{definition.19.1.9}{Definition\nobreakspace 19.1.9\null }).
Then $\mathbf A$ below belongs to $(\mathrm{St}_{k,\eta_0}^{\mathrm{fix},d})_p$ (\lk{definition.19.3.4}{Definition\nobreakspace 19.3.4\null }), and the following chains exist in the sense of \lk{definition.24.4.43}{Definition\nobreakspace 24.4.43\null }.
\begin{enumerate}[label=\textup{(\roman*)}]
  \item\ilb{item:gnerve-tame-section-deformation-deformation-tame-section}
    For $E\in(\CoreCh_k^{\mathrm{fix,avoid,tame},d})_p$, put $\mathbf A=\pi_{\mathrm{Stair},k}^{\mathrm{fix,avoid,tame}}(E)$.
    There is a fibrewise deformation chain of length $2k+1$ in $\Past_{\mathrm{tame}}^+$ over $\mathbf A$ from $E$ to $\operatorname{Sec}_{k,\eta_0}^{\mathrm{tame}}(\mathbf A)$ (\lk{lemma.24.4.42}{Lemma\nobreakspace 24.4.42\null }).
  \item\ilb{item:gnerve-tame-section-deformation-original}
    For $E\in(\CoreCh_k^{\mathrm{fix,avoid},d})_p$, put $\mathbf A=\pi_{\mathrm{Stair},k}^{\mathrm{fix,avoid}}(E)$.
    There is a fibrewise deformation chain of length $2k+1$ in $\Past^+$ over $\mathbf A$ from $E$ to $\operatorname{Sec}_{k,\eta_0}(\mathbf A)$ (\lk{lemma.19.3.6}{Lemma\nobreakspace 19.3.6\null }, \lk{lemma.24.4.38}{Lemma\nobreakspace 24.4.38\null }).
\end{enumerate}
\end{lemma}
\begin{proof}[prf:gnerve-tame-section-deformation]
\emph{The common staircase.}
In both cases, the projection takes the tuple
\[
  A^{(m)}=E\|_{D_{R_m}\times S_m\times Q}\qquad(0\leq m\leq k).
\]
Here $\|$ refines by the open faces of the cube, whereas $|$ only takes connected components (\lk{definition.17.1.4}{Definition\nobreakspace 17.1.4\null }, \lk{definition.13.2.9}{Definition\nobreakspace 13.2.9\null }).
The families $A^{(m)}$ are normal by \lk{lemma.17.1.10}{Lemma\nobreakspace 17.1.10\null }, applied on the suffixes, which are row-preserving base changes (\lk{theorem.13.9.1}{Theorem\nobreakspace 13.9.1\null }).
Their outer widths are at least $\eta_0$ in the box coordinates.
Indeed, on each open face of a facet, use the two-sided product of \lk{section*.2065}{Lemma\nobreakspace 17.1.10\null \nobreakspace\textup{{\textup  {(ii)}}\null }} with $J$ the set of all coordinates fixed on that face.
Keep the other fixed coordinates at their endpoints, and move the facet coordinate inward by $0\leq v<\eta_0$.
Face refinement separates $v=0$ from $0<v<\eta_0$, which gives exactly the product of \lk{definition.13.8.6}{Definition\nobreakspace 13.8.6\null } after rescaling.
For $r<m$, the collar of $D_{R_r}$ restricts to $S_m$ and lies in $\operatorname{int}(D_{R_m})$, since $R_r+\eta_0<R_m$.
Its coordinate segments therefore survive face refinement (\lk{lemma.17.1.7}{Lemma\nobreakspace 17.1.7\null }).
Moreover, $d_0A^{(m)}=A^{(m+1)}\|_{D_{R_m}}$ for $m<k$, since the larger cube adds no faces on the smaller one and component pullbacks compose (\lk{section*.1381}{Lemma\nobreakspace 13.3.3\null \nobreakspace\textup{{\textup  {(i)}}\null }}).
This proves the asserted membership by \lk{definition.19.2.6}{Definition\nobreakspace 19.2.6\null } and \lk{definition.19.3.4}{Definition\nobreakspace 19.3.4\null }.

\emph{Checks on restrictions.}
Write $I=[0,1]_s$ and $P=Q\times I$, a parameter polytope (\lk{definition.11.2.39}{Definition\nobreakspace 11.2.39\null }).
We will keep the face-refined restrictions equal to $A^{(m)}\times I$.
This preserves~\textup{(S-Box)} jointly, by taking the original nested-box charts constant in $s$ (\lk{section*.2327}{Definition\nobreakspace 19.2.1\null \nobreakspace\textup{\textup  {(S-Box)}\null }}, \lk{definition.17.1.21}{Definition\nobreakspace 17.1.21\null }, \lk{theorem.13.9.1}{Theorem\nobreakspace 13.9.1\null }).
We check both numerical bounds in the given coordinates.
They persist under external base change, because collars are tested on fibres (\lk{lemma.17.1.11}{Lemma\nobreakspace 17.1.11\null }) and the skeleton at each base point is the skeleton of the fibre (\lk{lemma.18.1.20}{Lemma\nobreakspace 18.1.20\null }, applied to a point).
Here and below, the base maps on suffixes, parameter products, and external simplices are row-preserving PL maps, so \lk{theorem.13.9.1}{Theorem\nobreakspace 13.9.1\null } and, in the tame case, \lk{lemma.24.2.24}{Lemma\nobreakspace 24.2.24\null } apply.

These bounds imply the qualitative condition for every box chart.
Indeed, a lifted chart extended by slope one sends $\pm(m+1)$ to $\pm R_m$ in each coordinate (\lk{section*.2075}{Construction\nobreakspace 17.1.15\null \nobreakspace\textup{{\textup  {(2)}}\null }}, \lk{lemma.17.1.19}{Lemma\nobreakspace 17.1.19\null }).
Its coordinate maps have a common Lipschitz bound $M\geq1$, by piecewise linearity on the compact chart domain and the exterior formula.
Thus width $\varepsilon/M$ maps into width $\varepsilon$ on each face collar, carrying coordinate segments to coordinate segments.
By monotonicity, the same map takes $\abs{y_i}\geq m+1-\varepsilon/M$ and $\abs{y_j}\leq m+1+\varepsilon/M$ for $j>i$ into $\abs{x_i}\geq R_m-\varepsilon$ and $\abs{x_j}\leq R_m+\varepsilon$ for $j>i$.
The fibre maps are PL homeomorphisms preserving dimensions, so this proves avoidance in the chart as well.

\emph{Agreement inside the collar.}
Put $R=R_0$, $A=A^{(0)}$, $\widehat A=\operatorname{ext}(A)$, and
\[
  \eta=\min\Bigl\{\frac{1}{16},\frac{\eta_0}{2R}\Bigr\},
  \qquad
  a'=R+\tfrac14\eta_0,
  \quad
  b'=R+\tfrac38\eta_0,
  \quad
  b''=R+\tfrac12\eta_0,
  \quad
  b=R+\tfrac58\eta_0.
\]
By \lk{lemma.24.4.41}{Lemma\nobreakspace 24.4.41\null } and \lk{notation.19.3.1}{Notation\nobreakspace 19.3.1\null },
\[
  R\bigl(1+\tfrac34\eta\bigr)\leq b'<b''<b<R+\eta_0<R+1.
\]
We claim that $E|_{D_b}=\widehat A|_{D_b}$.
The two families agree on $\operatorname{int}(D_R)$ by \lk{section*.2068}{Lemma\nobreakspace 17.1.13\null \nobreakspace\textup{{\textup  {(i)}}\null }}, and $\widehat A$ has end radius $R-\eta_0>0$ by \lk{section*.2072}{Lemma\nobreakspace 17.1.14\null \nobreakspace\textup{{\textup  {(ii)}}\null }}.
Clamp to $D_{R-\eta_0/2}$ one coordinate at a time.
For $x\in D_b$ with $J=\{j:\abs{x_j}>R-\tfrac12\eta_0\}$ nonempty, all changed coordinates, with their signs, stay in the face collar of $D_R$ for $J$ of width $\eta_0$, since $b-R<\eta_0$.
Every such segment therefore stays in a single piece of each partition.
For either partition, two points of $D_b$ with their base parameters thus lie in the same restricted piece exactly when their clamped points lie in the same interior piece.
Indeed, clamping takes every connected subset of one piece to a connected subset of that piece in the interior, and the segments connect each point to its image.
This proves the claim, also at corners.

We induct on $k$, for all $d$ and $p$, in both assertions.
Let $c=\tfrac18R\eta$ in~\lk{section*.2900}{\textup{{\textup  {(i)}}\null }} and $c=\tfrac14\eta_0$ in~\lk{section*.2901}{\textup{{\textup  {(ii)}}\null }}, so that $0<c<\eta_0$.

\emph{The first homotopy.}
Use $m=0$, $B=D_R$, $\delta_0=\tfrac18$, and $w_0(t,s)=\min\{1,T_1(t)+1-s\}$, with $T_1=0$ if $k=0$ (\lk{notation.19.1.1}{Notation\nobreakspace 19.1.1\null }, \lk{section*.2301}{Construction\nobreakspace 19.1.8\null \nobreakspace\textup{{\textup  {(2)}}\null }}).
The collar of width $\eta_0$ holds over the entire base, and avoidance over the zoom locus $Z_0=\{e_0\}\times Q$ of \lk{definition.24.4.28}{Definition\nobreakspace 24.4.28\null } holds in particular with margin $\tfrac12\eta_0$, since decreasing the margin shrinks every forbidden set.

In the tame case, take $\varepsilon_*=1$ and a tameness bound for $E$ (\lk{definition.24.1.12}{Definition\nobreakspace 24.1.12\null }).
Since $R\geq1$, these are collared box data (\lk{definition.24.4.28}{Definition\nobreakspace 24.4.28\null }), with $\eta_0'=R\eta$.
By \lk{proposition.24.4.31}{Proposition\nobreakspace 24.4.31\null }, their tame box exhaustion $H$ is a tame escape homotopy starting at $E$ and equal to $E\times I$ on $D_{R+c}$ and, if $k>0$, over $S_1$.
By \lk{section*.2886}{Lemma\nobreakspace 24.4.33\null \nobreakspace\textup{{\textup  {(ii)}}\null }}, the margin $c$ works over $\{e_0\}\times Q\times\{s\}$ for every $s$, hence over their union (\lk{lemma.18.1.20}{Lemma\nobreakspace 18.1.20\null }).

In the original case, take $\varepsilon_*=\tfrac12$ and $a_i=a'$, $b_i=b'$ for every $i$.
We have $R<a'<b'<R+\tfrac12\eta_0$, and $N_0(\tfrac12)$ lies in the given collar base (\lk{section*.2300}{Construction\nobreakspace 19.1.8\null \nobreakspace\textup{{\textup  {(1)}}\null }}).
Thus \lk{lemma.19.1.10}{Lemma\nobreakspace 19.1.10\null } gives an escape homotopy $H$ starting at $E$ and equal to $E\times I$ on $D_{R+c}=D_{a'}$ and, if $k>0$, over $S_1$.
At $(e_0,q,s)$, its spatial map is $y\mapsto z=\psi_{a',b'}^n(y,1-s)$ (\lk{section*.2302}{Construction\nobreakspace 19.1.8\null \nobreakspace\textup{{\textup  {(3)}}\null }}).
This is a PL homeomorphism onto an open box, also for $s=1$, when the image is $\operatorname{int}(D_{b'})$ (\lk{construction.19.1.4}{Construction\nobreakspace 19.1.4\null }, \lk{lemma.19.1.6}{Lemma\nobreakspace 19.1.6\null }).
Hence a point of the relative $(n-i)$-skeleton of the fibre of $H$ maps into the relative $(n-i)$-skeleton of the fibre of $E$.
Indeed, the fibre is flagged-stratified by \lk{lemma.18.1.20}{Lemma\nobreakspace 18.1.20\null }, so its strata are PL manifolds of pure dimension by \lk{section*.1466}{Lemma\nobreakspace 13.4.45\null \nobreakspace\textup{{\textup  {(i)}}\null }}, \lk{definition.13.4.5}{Definition\nobreakspace 13.4.5\null }, and \lk{section*.1296}{Proposition\nobreakspace 11.2.31\null \nobreakspace\textup{{\textup  {(i)}}\null }}, and taking components in an open subset preserves their dimensions.
Since each coordinate map is increasing and fixes $[-a',a']$ (\lk{lemma.19.1.5}{Lemma\nobreakspace 19.1.5\null }), the inequalities $\abs{y_i}\geq R-c$ and $\abs{y_j}\leq R+c$ for $j>i$ imply $\abs{z_i}\geq R-c$ and $z_j=y_j$ for $j>i$.
A violation of avoidance with margin $c$ would therefore contradict the original avoidance with margin $\eta_0>c$, also when $i=n$, where the conditions on $j$ are empty.

In either case, agreement on $D_{R+c}$ keeps $A\times I$ as the face-refined restriction and gives the joint collar width $c$, since all open face collars of that width lie there.
If $k>0$, agreement over $S_1$ keeps every later restriction and both bounds $\eta_0$.
If $k=0$, then $Z_0$ is the whole base, and $H|_{s=1}=\widehat A$ by \lk{section*.2882}{Proposition\nobreakspace 24.4.31\null \nobreakspace\textup{{\textup  {(ii)}}\null }} in the tame case and by \lk{section*.2306}{Lemma\nobreakspace 19.1.10\null \nobreakspace\textup{{\textup  {(iv)}}\null }} in the original case.
This is the required single homotopy by \lk{section*.2896}{Construction\nobreakspace 24.4.40\null \nobreakspace\textup{{\textup  {(1)}}\null }} and \lk{section*.2348}{Construction\nobreakspace 19.3.5\null \nobreakspace\textup{{\textup  {(1)}}\null }}.

\emph{The second homotopy for $k\geq1$.}
Use $A\times I$ as core, $E\times I$ as outer family, and the PL function $\mu(u,q,s)=\min\{1,u+s\}$, which satisfies $u\leq\mu(u,q,s)\leq1$.
The continuation of the product is $\widehat A\times I$ by the spatial pullback formula of \lk{construction.17.1.12}{Construction\nobreakspace 17.1.12\null }, \lk{construction.13.8.12}{Construction\nobreakspace 13.8.12\null }, and \lk{lemma.13.3.3}{Lemma\nobreakspace 13.3.3\null }.
In the tame case, form the tame collar ramp of \lk{construction.24.4.25}{Construction\nobreakspace 24.4.25\null } with $(R,\eta)$ in case~\lk{section*.2863}{Definition\nobreakspace 24.4.23\null \nobreakspace\textup{{\textup  {(3)}}\null }\nobreakspace\textup{{\textup  {(b)}}\null }}.
Indeed, $\eta_0<\tfrac14\leq\tfrac R4$, the continuation is invariant on both signed ends beyond $R-\eta_0$, $E\times I$ retains a tameness bound, and agreement holds on $D_{R(1+\frac34\eta)}$.
In the original case, form $\operatorname{Glue}$ of \lk{construction.19.3.2}{Construction\nobreakspace 19.3.2\null } in case~\lk{section*.2340}{Construction\nobreakspace 19.3.2\null \nobreakspace\textup{{\textup  {(2)}}\null }}, using agreement on $D_b$.
Thus \lk{proposition.24.4.26}{Proposition\nobreakspace 24.4.26\null }, with the constants of \lk{lemma.24.4.24}{Lemma\nobreakspace 24.4.24\null }, and \lk{lemma.19.3.3}{Lemma\nobreakspace 19.3.3\null } give homotopies in the respective sets of escape families.

The formulas may be restricted to parameter slices.
For the tame collar ramp, this is \lk{lemma.24.4.27}{Lemma\nobreakspace 24.4.27\null }.
For $\operatorname{Glue}$, write $\psi=\psi_{a',b'}$ and $\rho=\psi(\norm{x}_\infty,T_1)$.
The open sets
\[
  \{\rho<b'\},
  \qquad
  \{T_1>0,\ a'<\rho<b\},
  \qquad
  \{T_1>0,\ \rho>b''\}
\]
cover the domain, since $\psi(r,0)<b'$ and $a'<b'<b''<b$.
On each of them, component pullbacks compose, so restricting the formula gives the formula on the slice.
Equality of the resulting escape families on this open cover gives equality globally.
Indeed, their strata are connected PL manifolds as above, so every stratum is generated by its connected pieces on the cover, by subdividing paths.

At $s=0$, we have $\mu(u,q,0)=u$.
The tame collar ramp there is $H|_{s=1}$ by \lk{section*.2885}{Lemma\nobreakspace 24.4.33\null \nobreakspace\textup{{\textup  {(i)}}\null }}, whose core is $E\|_{D_R}=A$.
For $\operatorname{Glue}$, the first homotopy ends at the pullback of $E$ along $(x,t,q)\mapsto(z,t,q)$, where $z=\psi^n(x,T_1)$.
On the outer region, this is exactly the gluing formula.
On the inner and middle regions, $\norm{z}_\infty=\rho\leq b$, and $z$ has the same clamp to $D_R$ as $x$ by \lk{lemma.19.1.7}{Lemma\nobreakspace 19.1.7\null }.
There we may replace $E$ at $z$ by $\widehat A$, by agreement on $D_b$ and composition of component pullbacks.
The points $(z,t,q)$ and $(x,t,q)$ lie in one piece of $\widehat A$, as moving each to the common clamp within the coordinate ends shows.
Hence their two maps have identical inverse images of every piece.
This gives the inner formula, and also the middle one, since $\tau=T_1$ at $s=0$.

At $s=1$, we have $\mu=1$.
In both constructions, the map to the base of the outer family on $\{T_1>0\}$ then sends $(T_1,T_{>1},q)$ to $(1,T_{>1},q)$.
It factors through $S_1\times Q$, so the endpoint is the same construction with the prescribed tail $E|_{S_1}$.
For $\operatorname{Glue}$, this follows by composition on the outer region, the other two formulas being unchanged.
For the tame collar ramp, the outer family enters only through $\Theta^*E$ in \lk{section*.2866}{Construction\nobreakspace 24.4.25\null \nobreakspace\textup{{\textup  {(2)}}\null }}, which by composition now uses only this tail.

\emph{Deforming the tail.}
The suffix $E|_{S_1}$ has shift $d+1$, tuple $(A^{(1)},\ldots,A^{(k)})$, and the original bounds $\eta_0$ at its vertices and on its suffixes.
Indeed, these are the same cubes and subsets of the base, and the fibre tests above give the chart condition.
For~\textup{(S-Box)} on $S_m$ with $m\geq1$, all cubes $D_{R_1},\ldots,D_{R_m}$ have the common width $\eta_0$ there, so \lk{section*.2089}{Lemma\nobreakspace 17.1.29\null \nobreakspace\textup{{\textup  {(ii)}}\null }} applies to the restricted flagged-stratified family.
By induction, there are $2(k-1)+1$ homotopies to the corresponding suffix section.
Each such homotopy $K$ satisfies $K\|_{D_{R+1}}=A^{(1)}\times I$.
Since $b<R+1$, the outer faces of $D_{R+1}$ miss $D_b$, whence
\[
  K|_{D_b}=(E|_{S_1}\times I)|_{D_b}=(\widehat A|_{S_1}\times I)|_{D_b}.
\]
With $\mu=1$ and core $A\times I$, we may therefore apply \lk{proposition.24.4.26}{Proposition\nobreakspace 24.4.26\null } in case~\lk{section*.2862}{Definition\nobreakspace 24.4.23\null \nobreakspace\textup{{\textup  {(3)}}\null }\nobreakspace\textup{{\textup  {(a)}}\null }} with a tameness bound for $K$, or \lk{lemma.19.3.3}{Lemma\nobreakspace 19.3.3\null } in case~\lk{section*.2339}{Construction\nobreakspace 19.3.2\null \nobreakspace\textup{{\textup  {(1)}}\null }}.
The slice calculation shows that the resulting homotopies join end to end, starting at the endpoint of the second homotopy and ending at the section of \lk{section*.2897}{Construction\nobreakspace 24.4.40\null \nobreakspace\textup{{\textup  {(2)}}\null }} or of \lk{section*.2349}{Construction\nobreakspace 19.3.5\null \nobreakspace\textup{{\textup  {(2)}}\null }}.

\emph{Bounds and naturality.}
The second and all later homotopies equal $\widehat A\times I$ on $D_{R+c}$ and over $e_0$, and equal their outer family over $S_1$ (\lk{section*.2868}{Proposition\nobreakspace 24.4.26\null \nobreakspace\textup{{\textup  {(ii)}}\null }}, \lk{section*.2869}{Proposition\nobreakspace 24.4.26\null \nobreakspace\textup{{\textup  {(iii)}}\null }}, \lk{section*.2342}{Lemma\nobreakspace 19.3.3\null \nobreakspace\textup{{\textup  {(ii)}}\null }}).
This gives the first face-refined restriction $A\times I$ and the collar width $c$.
Over $e_0$, the end radius $R-\eta_0$ puts every point of the relative $(n-i)$-skeleton into $\{\abs{x_i}\leq R-\eta_0\}$ by \lk{section*.1514}{Lemma\nobreakspace 13.6.10\null \nobreakspace\textup{{\textup  {(i)}}\null }} with threshold zero and \lk{lemma.18.1.20}{Lemma\nobreakspace 18.1.20\null }, and $R-\eta_0<R-c$.
Thus $c$ also works for avoidance.
All later restrictions and joint positive bounds are those of $E\times I$ or of $K$.

Finally, the tame box exhaustion and the tame collar ramp commute strictly with external operators by \lk{lemma.24.4.32}{Lemma\nobreakspace 24.4.32\null } and \lk{lemma.24.4.27}{Lemma\nobreakspace 24.4.27\null }.
For the dyadic exhaustion, the spatial map depends only on $x$, $t$, $s$, and the fixed radii.
For $\operatorname{Glue}$, the open-cover argument for slices applies to every map $\Delta^{p'}\times I\to Q\times I$ induced by a simplicial operator.
Indeed, the three domains pull back to the same domains, the defining maps commute with the operator, and the continuation uses the same spatial map before and after base change, since the same collar width works.
Thus \lk{lemma.13.3.3}{Lemma\nobreakspace 13.3.3\null } gives strict commutation in both constructions, including for degeneracies.
Together with the induction, this gives the required naturality and, for $k\geq1$, the length $1+1+2(k-1)+1=2k+1$.
\end{proof}
\begin{lemma}[The avoidance core-chain projections are weak equivalences]
\label{lem:gnerve-avoid-left-bridge}
For all $n,k\geq0$, the maps (\lk{construction.24.4.37}{Construction\nobreakspace 24.4.37\null })
\begin{equations*}[c]
  \pi_{\mathrm{Stair},k}^{\mathrm{avoid,tame}}\colon\abs{\CoreCh_k^{\mathrm{avoid,tame}}}\xrightarrow{\;\simeq\;}\Stair(\NestR{n})_k,\\
  \iota_k\circ\pi_{\mathrm{Esc},k}^{\mathrm{avoid,tame}}\colon\abs{\CoreCh_k^{\mathrm{avoid,tame}}}\xrightarrow{\;\simeq\;}\PastR[+]{n}_k
\end{equations*}
are weak homotopy equivalences.
\end{lemma}
\begin{proof}[prf:gnerve-avoid-left-bridge]
For $n=0$, the source is a point by \lk{definition.24.4.34}{Definition\nobreakspace 24.4.34\null }, and both targets are equivalent to the point of \lk{convention.19.2.8}{Convention\nobreakspace 19.2.8\null } by \lk{theorem.19.3.8}{Theorem\nobreakspace 19.3.8\null } and \lk{theorem.19.4.6}{Theorem\nobreakspace 19.4.6\null }.
Suppose $n\geq1$.
Write $C$ for either $\CoreCh_k^{\mathrm{avoid,tame}}$ or $\CoreCh_k^{\mathrm{avoid}}$, and $F$ for its fixed-cube subset.
In the two cases, let $f\colon F\to\mathrm{St}_k^{\mathrm{fix}}$ be $\pi_{\mathrm{Stair},k}^{\mathrm{fix,avoid,tame}}$ and $\pi_{\mathrm{Stair},k}^{\mathrm{fix,avoid}}$ of \lk{construction.24.4.37}{Construction\nobreakspace 24.4.37\null }, respectively.

\emph{Step~1: fixing the cubes.}
Let $\phi\in(\Chart_k^{\mathrm{box}})_p$ lift $\mathbf B$, put $R=k+1$, and write $\Phi(y,t,u)=(h_u(y),t,u)$ with $h_u=\operatorname{ext}_1(\phi)(-,u)$.
By \lk{construction.17.1.18}{Construction\nobreakspace 17.1.18\null }, for each sign $\epsilon\in\{-1,1\}$,
\[
  h_{i,u}(s)=s+\phi_i(\epsilon R,u)-\epsilon R\qquad(\epsilon s\geq R).
\]
Thus each coordinate is a translation on each of its two exterior rays, and its inverse is a translation on each corresponding image ray.
On the middle strip $[-R,R]\times\Delta^p$, the map $(s,u)\mapsto(\phi_i(s,u),u)$ is a PL homeomorphism onto its compact image by \lk{section*.2075}{Construction\nobreakspace 17.1.15\null \nobreakspace\textup{{\textup  {(2)}}\null }}.
The image lies between the graphs of the two PL endpoint functions, both graphs included.
Over a common finite subdivision of $\Delta^p$ on which the endpoint functions are affine, these regions are polytopes meeting along faces.
Take geometric triangulations of the strip and of its image, and apply \lk{proposition.A.11.10}{Proposition\nobreakspace A.11.10\null } to this single map.
The resulting finite subdivisions give affine pieces for both directions, since the map carries each simplex bijectively onto its image simplex.
Let $M\geq1$ bound the absolute spatial slopes of all these pieces for all $i$, choosing an affine extension of the formula on each simplex.
Cutting a fibre interval at the breakpoints and adding the bounds on its subintervals gives the $M$-Lipschitz estimate for every coordinate in either direction, uniformly in $u$.
In each direction, the products of the resulting open intervals, open rays, and breakpoint singletons partition each spatial fibre into finitely many relatively open convex polyhedra on which the map is affine.

By \lk{lemma.17.1.19}{Lemma\nobreakspace 17.1.19\null }, $\Phi$ and $\Phi^{-1}$ are PL flag homeomorphisms over $\DSt{k}\times\Delta^p$, so pullback along either preserves escape families (\lk{lemma.18.1.15}{Lemma\nobreakspace 18.1.15\null }).
On each component-refined fibre, this is pullback along the spatial homeomorphism (\lk{section*.1381}{Lemma\nobreakspace 13.3.3\null \nobreakspace\textup{{\textup  {(i)}}\null }}).
Intersect each of its affine pieces with the inverse images of the cells of a finite polyhedral refinement.
The nonempty intersections give such a refinement of the pullback, since on each piece one substitutes affine functions into the defining equalities and strict inequalities (\lk{definition.24.1.2}{Definition\nobreakspace 24.1.2\null }).

To pull back a row chart $\varphi$ of spatial dimension $a$ over a row $S$, put $q=n-a$, and let $T$ be the PL homeomorphism of $\R^a\times S$ induced by the last $a$ coordinates of $\Phi$.
For the chart domain $V\times\Cone(L)$, the new chart is
\[
  \Phi^{-1}\circ\varphi\circ(T\times\id_{\Cone(L)})\quad\text{on }T^{-1}(V)\times\Cone(L).
\]
Indeed, $T^{-1}(V)$ is connected and relatively open, and the two changes of coordinates cancel on projection to $\R^a\times S$.
The homeomorphism $\Phi^{-1}$ carries the components of the pieces in the chart image to the corresponding components in its inverse image, and it carries the old zero section to the new one (\lk{definition.13.2.16}{Definition\nobreakspace 13.2.16\null }, \lk{definition.11.2.44}{Definition\nobreakspace 11.2.44\null }).
For $x,x'$ on one new leaf, the points $y=h_u(x)$ and $y'=h_u(x')$ lie on the old leaf with the same cone and row parameters (\lk{definition.24.1.11}{Definition\nobreakspace 24.1.11\null }).
If the old slope bound is $\Lambda$, then for $0<a<n$,
\[
  \norm{(x-x')_{\leq q}}_\infty\leq M\norm{(y-y')_{\leq q}}_\infty\leq M\Lambda\norm{(y-y')_{>q}}_\infty\leq M^2\Lambda\norm{(x-x')_{>q}}_\infty.
\]
For $q=0$ there is no head to bound, and for $a=0$ the row and cone parameters determine the entire chart input, so $x=x'$.
Empty leaves impose no condition.
Interchanging $\Phi$ and $\Phi^{-1}$ gives the same estimate.
Thus membership in the tame escape subset is the same in both coordinates (\lk{definition.24.1.12}{Definition\nobreakspace 24.1.12\null }, \lk{notation.24.1.13}{Notation\nobreakspace 24.1.13\null }).

For $0\leq m\leq k$, the restriction of $\phi$ to $D_{m+1}$ lifts the prefix ending at $B_m$ and sends corresponding open faces to one another.
Hence pulling back the face-refined restriction on the suffix $\Delta^{[m,k]}$ gives the face-refined restriction of $\Phi^*E$ there (\lk{notation.17.1.16}{Notation\nobreakspace 17.1.16\null }, \lk{section*.1381}{Lemma\nobreakspace 13.3.3\null \nobreakspace\textup{{\textup  {(i)}}\null }}).
If~\textup{(S-Box)} holds for $(\mathbf B,E)$, this restriction belongs to $(\sNest^{\mathrm{fix}}_{k-m,m})_p$ by \lk{lemma.17.1.22}{Lemma\nobreakspace 17.1.22\null }.
Conversely, given~\textup{(S-Box)} for the fixed cubes, the identity chart gives membership in this same fixed complex by that lemma.
The face- and row-preserving PL identification transports the substratification back to the moving box (\lk{definition.13.2.11}{Definition\nobreakspace 13.2.11\null }, \lk{section*.1383}{Lemma\nobreakspace 13.3.3\null \nobreakspace\textup{{\textup  {(iii)}}\null }}), and the restricted chart witnesses \lk{definition.17.1.21}{Definition\nobreakspace 17.1.21\null }.
This proves that the tests for~\textup{(S-Box)} are equivalent.
Moreover, the test for~\textup{(S-Esc-avoid)} in $\phi$ is exactly the test for $\Phi^*E$ in the identity chart.
On either side, one chosen lift suffices by \lk{section*.2891}{Lemma\nobreakspace 24.4.35\null \nobreakspace\textup{{\textup  {(i)}}\null }}, the width being allowed to decrease on changing lifts.

Consequently, we have an isomorphism
\[
  C\times_{\operatorname{BoxCh}_k}\Chart_k^{\mathrm{box}}\xrightarrow{\;\cong\;}\Chart_k^{\mathrm{box}}\times F,
  \qquad
  ((\mathbf B,E),\phi)\longmapsto(\phi,\Phi^*E).
\]
The inverse recovers $\mathbf B$ from the values at $\pm(m+1)$ for $0\leq m\leq k$ and pulls back along $\Phi^{-1}$.
The extension formula commutes with parameter substitution, so both assignments are simplicial by \lk{section*.1381}{Lemma\nobreakspace 13.3.3\null \nobreakspace\textup{{\textup  {(i)}}\null }} on each row.
The projections of the left side to $C$ and of the right side to $F$ are trivial Kan fibrations by \lk{lemma.17.1.26}{Lemma\nobreakspace 17.1.26\null } and \lk{proposition.A.9.10}{Proposition\nobreakspace A.9.10\null }, as pullbacks of the chart map and of the map from the contractible Kan complex of charts to a point, respectively.
The section of the latter projection at the identity chart is therefore a weak equivalence, and its composite through the inverse isomorphism with the former projection is the inclusion $F\hookrightarrow C$.
Hence this inclusion is a weak equivalence.

\emph{Step~2: the fixed-cube projections.}
Take a finite ordered simplicial pair $Y_0\subseteq Y$ and maps $\alpha_0\colon Y_0\to F$ and $\beta\colon Y\to\mathrm{St}_k^{\mathrm{fix}}$ with $f\alpha_0=\beta|_{Y_0}$.
For every nondegenerate simplex $\sigma$ of $Y$, take positive inner collar widths and an outer collar width for each entry of $\beta(\sigma)$.
These exist by \lk{definition.19.2.6}{Definition\nobreakspace 19.2.6\null }, \lk{definition.17.1.6}{Definition\nobreakspace 17.1.6\null }, and the uniform facet collars in \lk{definition.13.8.7}{Definition\nobreakspace 13.8.7\null }, transported to the cube of that entry by \lk{definition.17.1.5}{Definition\nobreakspace 17.1.5\null }.
For every nondegenerate simplex $\tau$ of $Y_0$ and each $m$, take one witness for the collar on $\Delta^{[m,k]}$ and for the avoidance at $e_m$ of $\alpha_0(\tau)$ in the \emph{identity chart} (\lk{section*.2888}{Definition\nobreakspace 24.4.34\null \nobreakspace\textup{{\textup  {(1)}}\null }}).
Let $\eta_0$ be the minimum of $\tfrac18$ and all these finitely many positive numbers, so that $\eta_0=\tfrac18$ if there are no others.
Shrinking the widths restricts the collar products and shrinks the forbidden regions of \lk{definition.19.1.9}{Definition\nobreakspace 19.1.9\null }.
Thus $\beta(\sigma)$ satisfies \lk{definition.19.3.4}{Definition\nobreakspace 19.3.4\null } at $d=0$ with width $\eta_0$, the successive face identities already holding in the staircase, and each $\alpha_0(\tau)$ has collar width and avoidance margin $\eta_0$ in the fixed coordinates.

On the nondegenerate simplices $\sigma$ of $Y$, put
\[
  \gamma(\sigma)=
  \begin{cases}
    \operatorname{Sec}_{k,\eta_0}^{\mathrm{tame}}(\beta(\sigma)) & \text{for }F=\CoreCh_k^{\mathrm{fix,avoid,tame}},\\
    \operatorname{Sec}_{k,\eta_0}(\beta(\sigma)) & \text{for }F=\CoreCh_k^{\mathrm{fix,avoid}}.
  \end{cases}
\]
By \lk{lemma.24.4.42}{Lemma\nobreakspace 24.4.42\null } and \lk{lemma.19.3.6}{Lemma\nobreakspace 19.3.6\null } at $d=0$, these are strict core chains, tame in the first case, which fit together on faces and project to $\beta(\sigma)$.
They take values in $F$ by \lk{lemma.24.4.38}{Lemma\nobreakspace 24.4.38\null }.
Every face of a nondegenerate simplex of $Y$ is nondegenerate, and every weakly increasing vertex tuple is obtained uniquely by repeating the vertices of a strictly increasing one (\lk{definition.14.1.2}{Definition\nobreakspace 14.1.2\null }).
Thus the assignments extend by degeneracies to a simplicial map $\gamma\colon Y\to F$ with $f\gamma=\beta$.

For each nondegenerate $p$-simplex $\tau$ of $Y_0$, apply \lk{section*.2900}{Lemma\nobreakspace 24.4.44\null \nobreakspace\textup{{\textup  {(i)}}\null }} in the first case and \lk{section*.2901}{Lemma\nobreakspace 24.4.44\null \nobreakspace\textup{{\textup  {(ii)}}\null }} in the second, with $d=0$, $E=\alpha_0(\tau)$, and $\mathbf A=f(E)=\beta(\tau)$.
Here the fixed-cube projection of $E$ is given by the restriction formula of \lk{construction.19.2.7}{Construction\nobreakspace 19.2.7\null }, extended to $F$ by \lk{construction.24.4.37}{Construction\nobreakspace 24.4.37\null }.
The common $\eta_0$ gives $2k+1$ homotopies from $\alpha_0(\tau)$ to $\gamma(\tau)$ over $\beta(\tau)$, compatible with faces (\lk{definition.24.4.43}{Definition\nobreakspace 24.4.43\null }), including the single homotopy for $k=0$.

For each homotopy, pull its family back along the affine simplices $\lambda\colon\Delta^r\to\Delta^p\times[0,1]$ of the ordered prism, leaving the directed variable unchanged.
This row-preserving PL base change preserves escape families and, in the first case, tameness with finite polyhedral fibres (\lk{section*.1552}{Theorem\nobreakspace 13.9.1\null \nobreakspace\textup{{\textup  {(iii)}}\null }}, \lk{section*.2744}{Lemma\nobreakspace 24.2.24\null \nobreakspace\textup{{\textup  {(i)}}\null }}).
On each suffix and each open face of its cube, restriction commutes with this pullback by \lk{section*.1384}{Lemma\nobreakspace 13.3.3\null \nobreakspace\textup{{\textup  {(iv)}}\null }}.
Since the homotopy lies over $\beta(\tau)\times[0,1]$, its pullback therefore has the tuple $(\pr_{\Delta^p}\lambda)^*\beta(\tau)$.
The projection of a prism simplex to $\Delta^p$ is induced by an ordinal map, so this tuple belongs to $\mathrm{St}_k^{\mathrm{fix}}$.
Its entries give~\textup{(S-Box)} by \lk{construction.17.3.25}{Construction\nobreakspace 17.3.25\null } and \lk{definition.17.1.21}{Definition\nobreakspace 17.1.21\null } with the identity charts.
The collar widths and avoidance margins supplied jointly on the prism persist in the fixed coordinates, because the fibres repeat (\lk{section*.1381}{Lemma\nobreakspace 13.3.3\null \nobreakspace\textup{{\textup  {(i)}}\null }}, \lk{lemma.17.1.11}{Lemma\nobreakspace 17.1.11\null }, \lk{lemma.18.1.19}{Lemma\nobreakspace 18.1.19\null }).
Thus~\textup{(S-Esc-avoid)} follows by \lk{section*.2891}{Lemma\nobreakspace 24.4.35\null \nobreakspace\textup{{\textup  {(i)}}\null }}.
The pullbacks agree on common faces by composition and the face compatibility of the chains, so they give homotopies on $Y_0\times\Delta^1$ in $F$ over $\beta|_{Y_0}$.
After realization, concatenate them while keeping $\abs{\beta}$ fixed.
The resulting square admits the diagonal $\abs{\gamma}$, also when $Y_0$ is empty.
By \lk{definition.14.1.3}{Definition\nobreakspace 14.1.3\null } and \lk{lemma.14.1.4}{Lemma\nobreakspace 14.1.4\null }, $f$ is a weak equivalence in both cases.

\emph{Step~3: comparison with strict core chains.}
The staircase projection from $\abs C$, restricted to $\abs F$, is $\abs f$ followed by the equivalence from $\abs{\mathrm{St}_k^{\mathrm{fix}}}$ to $\Stair(\NestR{n})_k$ of \lk{lemma.17.3.26}{Lemma\nobreakspace 17.3.26\null }.
Indeed, in the zigzag of \lk{lemma.7.1.35}{Lemma\nobreakspace 7.1.35\null }, the evaluation on the representable indexed by $m$ uses the suffix $[m,k]$ and the prefix $[0,m]$.
By \lk{construction.19.2.3}{Construction\nobreakspace 19.2.3\null } and \lk{construction.24.4.37}{Construction\nobreakspace 24.4.37\null }, this gives exactly entry $m$ of $f$, with its fixed boxes included among the moving boxes.
Both maps then use the inverse of the same restriction equivalence (\lk{section*.2335}{Construction\nobreakspace 19.2.5\null \nobreakspace\textup{{\textup  {(2)}}\null }}).
Steps~1 and~2 thus show, by two-out-of-three, that both staircase projections are equivalences.

By \lk{lemma.24.4.38}{Lemma\nobreakspace 24.4.38\null }, we have inclusions
\[
  \abs{\CoreCh_k^{\mathrm{avoid,tame}}}\longrightarrow\abs{\CoreCh_k^{\mathrm{avoid}}}\longleftarrow\abs{\CoreCh_k}.
\]
All three staircase projections agree along the arrows, and the strict one is an equivalence by \lk{theorem.19.3.8}{Theorem\nobreakspace 19.3.8\null }.
Thus both arrows are weak equivalences by two-out-of-three.
Forgetting the boxes from the middle space gives a map to $\PastR[+]{n}_k$ whose composite with the right arrow is the equivalence of \lk{theorem.19.4.6}{Theorem\nobreakspace 19.4.6\null }.
It is therefore a weak equivalence, and so is its composite with the left arrow, which is $\iota_k\circ\pi_{\mathrm{Esc},k}^{\mathrm{avoid,tame}}$.
\end{proof}

\begin{lemma}[The cutoff collar homotopy preserves uniform tameness]
\label{lem:gnerve-tame-cutoff-collar}
Let $n\geq1$, $k\geq0$, $0\leq m\leq k$, let $P$ be a parameter polytope, and let $B\subset\R^n$, $\delta_m,\delta,\epsilon$, and $E\in\Past_{\mathrm{tame},\Lambda}^+(\FlagR{n}\times\DSt{k}\times P)$ satisfy the avoidance and separation hypotheses of \lk{lemma.19.1.14}{Lemma\nobreakspace 19.1.14\null }. Then the cutoff collar homotopy $\mathcal E=((x,t,p,s)\mapsto(G_s(x,t),t,p))^*E$ of \lk{lemma.19.1.14}{Lemma\nobreakspace 19.1.14\null } belongs to $\Past_{\mathrm{tame},\Lambda L_G}^+(\FlagR{n}\times\DSt{k}\times(P\times[0,1]_s))$ for a constant $L_G\geq1$ depending only on $(B,\delta_m,\delta,\epsilon)$.
Moreover, the assignment $E\mapsto\mathcal E$ commutes strictly with base change along PL maps $P'\to P$.
\end{lemma}
\begin{proof}[prf:gnerve-tame-cutoff-collar]
\emph{Step~1: $G_s(-,t)$ is uniformly $L_G$-Lipschitz.}
Write $B=\prod_{i=1}^n[-M_i,M_i]$ (\lk{construction.19.1.12}{Construction\nobreakspace 19.1.12\null }), with $M_1,\ldots,M_n\geq1$, so that $B^{+2}=\prod_{i=1}^n[-M_i-2,M_i+2]$ (\lk{notation.17.1.2}{Notation\nobreakspace 17.1.2\null }).
Let $H\colon\R^n\times[0,\epsilon]\to\R^n$ be the map of \lk{lemma.19.1.13}{Lemma\nobreakspace 19.1.13\null }; it depends only on $(B,\delta,\epsilon)$, and for every $(x,t,s)\in\R^n\times\Delta^k\times[0,1]$ we have $G_s(x,t)=H(x,\epsilon\min\{s,\theta_m(t)\})$.
At the $m$th vertex $e_m\in\Delta^k$, we have $T_m(e_m)=1$ (\lk{definition.13.4.1}{Definition\nobreakspace 13.4.1\null }), hence $\theta_m(e_m)=1$ (\lk{section*.2310}{Construction\nobreakspace 19.1.12\null \nobreakspace\textup{{\textup  {(2)}}\null }}), so for every $(x,u)\in\R^n\times[0,\epsilon]$ we have $H(x,u)=G_{u/\epsilon}(x,e_m)$.
Hence $H$ is PL (\lk{construction.19.1.12}{Construction\nobreakspace 19.1.12\null }, \lk{section*.1241}{Lemma\nobreakspace 11.1.13\null \nobreakspace\textup{{\textup  {(ii)}}\null }}), and for every $(x,u)\in\R^n\times[0,\epsilon]$ with $x\notin B^{+1}$ we have $H(x,u)=x$ (\lk{section*.2312}{Lemma\nobreakspace 19.1.13\null \nobreakspace\textup{{\textup  {(i)}}\null }}).
Equip the compact box $B^{+2}\times[0,\epsilon]\subseteq\R^{n+1}$ and $\R^n$ with affine triangulations representing their Euclidean PL structures.
Because $H$ depends only on $(B,\delta,\epsilon)$, \lk{lemma.11.1.14}{Lemma\nobreakspace 11.1.14\null } and \lk{lemma.11.1.12}{Lemma\nobreakspace 11.1.12\null } yield a finite affine triangulation $\mathcal K$ of $B^{+2}\times[0,\epsilon]$, depending only on $(B,\delta,\epsilon)$, on every closed simplex of which $H$ is affine.
Because $M_1,\ldots,M_n\geq1$ and $\epsilon>0$, the box $B^{+2}\times[0,\epsilon]$ is the closure of its nonempty open interior $\operatorname{int}(B^{+2})\times(0,\epsilon)$ in $\R^{n+1}$.
The union of the closed simplices of $\mathcal K$ of dimension at most $n$ is a finite union of closed subsets of affine hyperplanes in $\R^{n+1}$ and therefore has empty interior in $\R^{n+1}$.
Hence $\operatorname{int}(B^{+2})\times(0,\epsilon)$ is contained in the closure of the union of the closed $(n+1)$-simplices of $\mathcal K$; because that finite union is closed, the closed $(n+1)$-simplices of $\mathcal K$ cover $B^{+2}\times[0,\epsilon]$.
Together with the $2n$ closed exterior slabs
\[
  \bigl\{(x,u)\in\R^n\times[0,\epsilon]:x_i\geq M_i+2\bigr\}
  \quad\text{and}\quad
  \bigl\{(x,u)\in\R^n\times[0,\epsilon]:x_i\leq -M_i-2\bigr\}
  \qquad(1\leq i\leq n),
\]
the closed $(n+1)$-simplices of $\mathcal K$ form a finite cover $C_1,\ldots,C_N$ of $\R^n\times[0,\epsilon]$ by closed $(n+1)$-dimensional convex polyhedra.
On each exterior slab for coordinate $i$, every point $(x,u)$ satisfies $\abs{x_i}\geq M_i+2>M_i+1$, so $x\notin B^{+1}$ and $H(x,u)=x$.
For every $1\leq r\leq N$, the polyhedron $C_r$ has nonempty interior in $\R^{n+1}$, so there exist a unique linear map $A_r\colon\R^n\to\R^n$ and unique vectors $c_r,d_r\in\R^n$ such that
\[
  H(x,u)=A_r x+c_r u+d_r
  \qquad\bigl((x,u)\in C_r\bigr).
\]
Define the constant
\[
  L_G=\max\Bigl\{1,\,\max_{1\leq r\leq N}\norm{A_r}_\infty\Bigr\},
\]
where $\norm{A_r}_\infty=\sup_{\norm{v}_\infty\leq1}\norm{A_r v}_\infty$; then $L_G\geq1$ depends only on $(B,\delta,\epsilon)$.
To verify the Lipschitz bound, fix $u_0\in[0,\epsilon]$ and $x',y'\in\R^n$, and set $\gamma(\tau)=((1-\tau)x'+\tau y',\,u_0)$ for $\tau\in[0,1]$.
For every $1\leq r\leq N$, the preimage $J_r=\{\tau\in[0,1]:\gamma(\tau)\in C_r\}$ is closed and convex, hence either empty or a closed interval $[\tau_r^-,\tau_r^+]\subseteq[0,1]$.
Let $0=\tau_0<\tau_1<\cdots<\tau_\ell=1$ be the increasing enumeration of $\{0,1\}$ together with the endpoints $\tau_r^-$ and $\tau_r^+$ of all nonempty sets $J_r$.
For each $1\leq\nu\leq\ell$, because $\bigcup_{r=1}^N C_r=\R^n\times[0,\epsilon]$, the midpoint $\tfrac12(\tau_{\nu-1}+\tau_\nu)$ belongs to $J_{r(\nu)}=[\tau_{r(\nu)}^-,\tau_{r(\nu)}^+]$ for some $1\leq r(\nu)\leq N$.
Since neither $\tau_{r(\nu)}^-$ nor $\tau_{r(\nu)}^+$ lies in $(\tau_{\nu-1},\tau_\nu)$, we have $[\tau_{\nu-1},\tau_\nu]\subseteq J_{r(\nu)}$.
Set $x^{(\nu)}=(1-\tau_\nu)x'+\tau_\nu y'$ for $0\leq\nu\leq\ell$.
Then, for every $1\leq\nu\leq\ell$, both $(x^{(\nu-1)},u_0)$ and $(x^{(\nu)},u_0)$ lie in $C_{r(\nu)}$, so the triangle inequality gives the bound
\begin{align*}
  \norm{H(y',u_0)-H(x',u_0)}_\infty
  &\leq\sum_{\nu=1}^\ell\norm{H(x^{(\nu)},u_0)-H(x^{(\nu-1)},u_0)}_\infty
  =\sum_{\nu=1}^\ell\norm{A_{r(\nu)}(x^{(\nu)}-x^{(\nu-1)})}_\infty\\
  &\leq L_G\sum_{\nu=1}^\ell(\tau_\nu-\tau_{\nu-1})\norm{y'-x'}_\infty
  =L_G\norm{y'-x'}_\infty.
\end{align*}
Hence, for every $u\in[0,\epsilon]$, the map $H(-,u)$ is $L_G$-Lipschitz in the sup norm, and therefore, for every $(t,s)\in\Delta^k\times[0,1]$, the map $G_s(-,t)$ is $L_G$-Lipschitz in the sup norm.

\emph{Step~2: every fibre of $\mathcal E$ is a finite polyhedral partition.}
By the assumed avoidance and separation, \lk{lemma.19.1.14}{Lemma\nobreakspace 19.1.14\null } gives an escape family $\mathcal E$.
Fix $(t,p,s)\in\DSt{k}\times P\times[0,1]$, and put $u=\epsilon\min\{s,\theta_m(t)\}\in[0,\epsilon]$.
By \lk{section*.1381}{Lemma\nobreakspace 13.3.3\null \nobreakspace\textup{{\textup  {(i)}}\null }}, the fibre $i_{(t,p,s)}^*\mathcal E$ is the component pullback of the fibre $i_{(t,p)}^*E$ along $G_s(-,t)=H(-,u)$.
For every $1\leq r\leq N$, because $C_r$ is a closed $(n+1)$-simplex or a closed exterior slab, there exist finitely many affine functions $\ell_{r,1},\ldots,\ell_{r,m_r}\colon\R^n\times\R\to\R$ such that $C_r$ has the half-space presentation
\[
  C_r=\bigl\{(x,v)\in\R^n\times\R:\ell_{r,j}(x,v)\geq0\text{ for every }1\leq j\leq m_r\bigr\}.
\]
For every $1\leq r\leq N$, put $Q_r=\{x\in\R^n:(x,u)\in C_r\}$; because $\bigcup_{r=1}^N C_r=\R^n\times[0,\epsilon]$, we have $\bigcup_{r=1}^N Q_r=\R^n$.
Let $\mathcal A_u$ be the hyperplane arrangement in $\R^n$ (\lk{definition.24.1.3}{Definition\nobreakspace 24.1.3\null }) consisting of all affine hyperplanes $\{x\in\R^n:\ell_{r,j}(x,u)=0\}$ for which $1\leq r\leq N$, $1\leq j\leq m_r$, and the affine function $x\mapsto\ell_{r,j}(x,u)$ is nonconstant.
By \lk{lemma.24.1.4}{Lemma\nobreakspace 24.1.4\null }, the faces of $\mathcal A_u$ form a finite partition of $\R^n$ into relatively open convex polyhedra (\lk{definition.24.1.2}{Definition\nobreakspace 24.1.2\null }).
Let $F_0$ be a face of $\mathcal A_u$.
For every $1\leq r\leq N$ and every $1\leq j\leq m_r$, the sign of $x\mapsto\ell_{r,j}(x,u)$ is constant on $F_0$: if $x\mapsto\ell_{r,j}(x,u)$ is nonconstant, then its zero hyperplane belongs to $\mathcal A_u$, so $\ell_{r,j}(-,u)$ is a nonzero scalar multiple of that hyperplane's defining function and has constant sign on $F_0$; if $x\mapsto\ell_{r,j}(x,u)$ is constant, then its sign is constant on $\R^n$.
Hence, for every $1\leq r\leq N$, either $F_0\subseteq Q_r$ or $F_0\cap Q_r=\varnothing$.
Since $F_0$ is nonempty (\lk{definition.24.1.3}{Definition\nobreakspace 24.1.3\null }) and $\bigcup_{r=1}^N Q_r=\R^n$, there exists $1\leq r\leq N$ such that $F_0\subseteq Q_r$; thus, for every $x\in F_0$, $H(x,u)=A_r x+c_r u+d_r$.
By \lk{notation.24.1.13}{Notation\nobreakspace 24.1.13\null } and \lk{definition.24.1.2}{Definition\nobreakspace 24.1.2\null }, there is a finite partition $\mathcal R$ of $\R^n$ into relatively open convex polyhedra such that every piece of $i_{(t,p)}^*E$ is a union of pieces of $\mathcal R$.
For every face $F$ of $\mathcal A_u$ and every $R\in\mathcal R$, the restriction $H(-,u)|_F$ is the restriction of an affine map $\R^n\to\R^n$, so $F\cap H(-,u)^{-1}(R)$ is defined in $\R^n$ by the defining affine equalities and strict affine inequalities of $F$ together with the pullbacks along that affine map of those of $R$.
Hence the nonempty intersections $F\cap H(-,u)^{-1}(R)$, as $F$ ranges over the faces of $\mathcal A_u$ and $R\in\mathcal R$, form a finite partition of $\R^n$ into relatively open convex polyhedra.
For every face $F$ of $\mathcal A_u$ and every $R\in\mathcal R$, if $F\cap H(-,u)^{-1}(R)$ is nonempty, then it is convex and therefore connected, and $R$ lies in a single piece of $i_{(t,p)}^*E$, so $F\cap H(-,u)^{-1}(R)$ lies in a single connected component of the inverse image of that piece under $H(-,u)$.
Therefore every piece of $i_{(t,p,s)}^*\mathcal E$ is a union of pieces of this partition, which shows that $i_{(t,p,s)}^*\mathcal E$ is a finite polyhedral partition of $\R^n$ (\lk{definition.24.1.2}{Definition\nobreakspace 24.1.2\null }).

\emph{Step~3: $\mathcal E$ is $\Lambda L_G$-tame.}
Fix $e'=(x_0,t_0,p_0,s_0)$ over the row $S'=S\times[0,1]$, where $S=\Row_j^k\times P$.
At $e=\Gamma_{\mathrm{cut}}(e')$, choose a row chart $\varphi\colon V\times\Cone(L)\to W$ of $E_S$ with slopes at most $\Lambda$ (\lk{definition.24.1.12}{Definition\nobreakspace 24.1.12\null }).
Its spatial dimension $a=n-q$ is the relative spatial dimension at $e$ by \lk{section*.1466}{Lemma\nobreakspace 13.4.45\null \nobreakspace\textup{{\textup  {(i)}}\null }} and \lk{definition.13.4.5}{Definition\nobreakspace 13.4.5\null }, and also at $e'$ by \lk{section*.2319}{Lemma\nobreakspace 19.1.14\null \nobreakspace\textup{{\textup  {(iv)}}\null }}.
Write $x=(z,w)\in\R^q\times\R^a$, $x_0=(z_0,w_0)$, and $\beta'=(t,p,s)$.
By \lk{section*.2321}{Lemma\nobreakspace 19.1.14\null \nobreakspace\textup{{\textup  {(iv)}}\null }\nobreakspace\textup{{\textup  {(b)}}\null }}, on a product neighbourhood $U\times D$ of $e'$ in $\R^q\times(\R^a\times S')$, we have
\[
  \Gamma_{\mathrm{cut}}(z,w,\beta')=(z,h(w,\beta')),
  \qquad
  h(w,\beta')=\bigl(G_s((z_0,w),t)_{>q},t,p\bigr).
\]
The displayed formula defines $h$ on all of $\R^a\times S'$, and $h$ is PL by \lk{construction.19.1.12}{Construction\nobreakspace 19.1.12\null }.

Apply \lk{lemma.11.2.45}{Lemma\nobreakspace 11.2.45\null } with the spatial factor $\R^q$, the base map $h\colon\R^a\times S'\to\R^a\times S$, and the component of $h^{-1}(V)$ through $(w_0,t_0,p_0,s_0)$.
In the notation of \lk{definition.24.1.11}{Definition\nobreakspace 24.1.11\null }, the resulting cone chart is
\[
  \psi(b',c)=\bigl(F^\varphi_c(h(b')),b'\bigr),
  \qquad
  b'=(w,\beta').
\]
Choose a connected open neighbourhood $V'$ of $(w_0,t_0,p_0,s_0)$ in that component and $\eta>0$ such that $\psi(V'\times\Cone_{<\eta}(L))\subseteq U\times D$.
This is possible by continuity at the vertex, local connectedness of the base polyhedron, and compactness of $L$.
Restrict to this product and precompose with $\id_{V'}\times\operatorname{sh}_\eta$ of \lk{lemma.11.2.38}{Lemma\nobreakspace 11.2.38\null }, chosen for a finite triangulation of $L$ compatible with its strata (\lk{lemma.11.5.3}{Lemma\nobreakspace 11.5.3\null }, \lk{lemma.11.1.12}{Lemma\nobreakspace 11.1.12\null }).
This gives a cone chart, since each product piece restricts to the connected product of $V'$ with the corresponding truncated cone piece (\lk{definition.11.2.15}{Definition\nobreakspace 11.2.15\null }, \lk{section*.1284}{Lemma\nobreakspace 11.2.24\null \nobreakspace\textup{{\textup  {(ii)}}\null }}).
For $L=\varnothing$, the cone is a point and the shrinking map is the identity.
On this image, the component partition is exactly the restriction of $\mathcal E_{S'}$, by the local formula and \lk{section*.1381}{Lemma\nobreakspace 13.3.3\null \nobreakspace\textup{{\textup  {(i)}}\null }}.
The zero section is the full intersection there with the inverse image of the stratum through $e$, by \lk{definition.13.2.16}{Definition\nobreakspace 13.2.16\null } for $\varphi$.
Being connected and containing $e'$, it is therefore the intersection with the stratum through $e'$.
This proves the row chart condition.

Two points $(z,w)$ and $(\bar z,\bar w)$ on a leaf of this chart over $\beta'$ map to one leaf of $\varphi$ over $(t,p)$, since the cone coordinate after shrinking is common to both.
Thus
\[
  \norm{z-\bar z}_\infty\leq\Lambda\norm{G_s((z_0,w),t)_{>q}-G_s((z_0,\bar w),t)_{>q}}_\infty\leq\Lambda L_G\norm{w-\bar w}_\infty.
\]
For $q=0$ the left side is zero, and for $a=0$ each nonempty leaf is a singleton.
This proves that $\mathcal E\in\Past_{\mathrm{tame},\Lambda L_G}^+(\FlagR{n}\times\DSt{k}\times(P\times[0,1]_s))$.

\emph{Step~4: $E\mapsto\mathcal E$ commutes with base change in $P$.}
For a PL map $f\colon P'\to P$, put $g=\id_{\DSt{k}}\times f$.
This map preserves rows, so $g^*E$ is $\Lambda$-tame with finite polyhedral fibres by \lk{section*.2744}{Lemma\nobreakspace 24.2.24\null \nobreakspace\textup{{\textup  {(i)}}\null }}.
Its fibres are those of $E$ at the image parameters by \lk{section*.1381}{Lemma\nobreakspace 13.3.3\null \nobreakspace\textup{{\textup  {(i)}}\null }}, so avoidance persists by \lk{lemma.18.1.19}{Lemma\nobreakspace 18.1.19\null }.
With $k$, $m$, and the order of the faces fixed, $G_s$ is independent of $P$.
Both orders of pullback are therefore, row by row, the component pullback of $E$ along $(x,t,p',s)\mapsto(G_s(x,t),t,f(p'))$ by \lk{definition.13.3.2}{Definition\nobreakspace 13.3.2\null } and \lk{section*.1381}{Lemma\nobreakspace 13.3.3\null \nobreakspace\textup{{\textup  {(i)}}\null }}, which gives strict equality.
\end{proof}

\begin{theorem}[Tame escape equivalence]
\label{thm:gnerve-tame-escape}
Let $n\geq0$.
For every $k\geq0$, the inclusion $\Past_{\mathrm{tame}}^+(\FlagR{n}\times\DSt{k}\times\Delta^\bullet)\hookrightarrow\Past^+(\FlagR{n}\times\DSt{k}\times\Delta^\bullet)$ induces a weak homotopy equivalence
\[
  \iota_k\colon\Past_{\mathrm{tame}}^+(\FlagR{n})_k\xrightarrow{\;\simeq\;}\PastR[+]{n}_k.
\]
These assemble into a levelwise weak homotopy equivalence $\iota\colon\Past_{\mathrm{tame}}^+(\FlagR{n})\xrightarrow{\simeq}\PastR[+]{n}$ of simplicial spaces commuting strictly with stabilization $X\mapsto X\times\R$.
\end{theorem}
\begin{proof}[prf:gnerve-tame-escape]
Fix $k\geq0$.
For $n=0$, both simplicial sets are singletons (\lk{definition.13.6.4}{Definition\nobreakspace 13.6.4\null }, \lk{section*.2715}{Convention\nobreakspace 24.2.7\null \nobreakspace\textup{{\textup  {(1)}}\null }}).
Let $n\geq1$, and put
\[
  Y=\Past_{\mathrm{tame}}^+(\FlagR{n}\times\DSt{k}\times\Delta^\bullet),
  \qquad
  f=\pi_{\mathrm{Esc},k}^{\mathrm{avoid,tame}}\colon\abs{\CoreCh_k^{\mathrm{avoid,tame}}}\longrightarrow\abs{Y}.
\]
The map $f$ forgets the boxes (\lk{construction.24.4.37}{Construction\nobreakspace 24.4.37\null }), and $\iota_kf$ is a weak homotopy equivalence by \lk{lemma.24.4.45}{Lemma\nobreakspace 24.4.45\null }.
By \lk{lemma.24.4.1}{Lemma\nobreakspace 24.4.1\null }, it suffices to deform each map $\beta\colon S^\ell\to\abs{Y}$, $\ell\geq0$, freely to a map factoring through $f$.
We shall impose exactly the collars and avoidance of \lk{section*.2888}{Definition\nobreakspace 24.4.34\null \nobreakspace\textup{{\textup  {(1)}}\null }}.

\emph{Reduction to finitely many families.}
The image of $\beta$ lies in $\abs K$ for a finite simplicial subset $K\subseteq Y$.
Indeed, if no such $K$ sufficed, choose successive image points outside the realization of the simplicial subset generated by the simplices chosen to represent the preceding points.
Each such subset is finite, since a simplex has only finitely many faces up to degeneracies.
For every simplicial subset, membership in its realization is constant on the image of the relative interior of each face of each simplex.
In fact, one tests whether the face supported by the positive barycentric coordinates belongs to the subset.
This test respects the realization relations, since a simplicial operator induces a surjection of the support onto its image, and this surjection has an order-preserving section.
Thus each simplex image meets the sequence in only finitely many points, at most one per open face.
Every subset of the sequence is closed in the quotient topology of the realization, since its inverse image on each simplex is a finite union of closed inverse images of points (\lk{proposition.A.9.8}{Proposition\nobreakspace A.9.8\null }).
This would give an infinite closed discrete subspace of the compact image.
As $\abs K$ is compact and $\abs K\to\abs Y$ is injective with Hausdorff target (\lk{proposition.A.9.8}{Proposition\nobreakspace A.9.8\null }), $\beta$ factors continuously through $\abs K$.

We deform the inclusion $K\to Y$ by successive simplicial homotopies.
For a $p$-simplex $\sigma$ of $K$, write $P_\sigma=\Delta^p$, and denote the current family by $E_\sigma$.
All choices will be common to the finitely many nondegenerate simplices.
Indeed, for every stratified PL base change $g$ sending rows into rows, the pullback is tame with finite polyhedral fibres (\lk{section*.2744}{Lemma\nobreakspace 24.2.24\null \nobreakspace\textup{{\textup  {(i)}}\null }}).
Its fibre at $c$ is the old fibre at $g(c)$ by \lk{section*.1381}{Lemma\nobreakspace 13.3.3\null \nobreakspace\textup{{\textup  {(i)}}\null }}.
Hence its relative skeleta are the inverse images of the old ones by \lk{lemma.18.1.19}{Lemma\nobreakspace 18.1.19\null }, and collar widths pull back by \lk{lemma.17.1.11}{Lemma\nobreakspace 17.1.11\null }.
In particular, the same choices work on degenerate simplices.
Whenever families over $\DSt{k}\times(P_\sigma\times[0,1])$ commute with external simplicial operators, they give a simplicial homotopy $K\times\Delta^1\to Y$.
On $(\sigma,\alpha)$ with $\alpha\colon[p]\to[1]$, pull back in the external variables along $u\mapsto(u,\abs{\alpha}(u))$.
These maps are affine and commute with precomposition, so the assertion follows by functoriality of base change (\lk{lemma.24.2.24}{Lemma\nobreakspace 24.2.24\null }).

\emph{The induction.}
Write $F_r=\Delta^{[r,k]}$ and $Q_{r,\sigma}=\{e_r\}\times P_\sigma$.
By induction on $0\leq m\leq k+1$, we construct, after $m$ steps, constant nested boxes $B_0\boxin\cdots\boxin B_{m-1}$ such that for every $r<m$ and every $\sigma$:
\begin{enumerate}[label=\textup{(\roman*)}]
  \item $B_r$ is collared in $E_\sigma$ over $F_r\times P_\sigma$ with width $\epsilon=\tfrac{1}{256}$ (\lk{definition.17.1.6}{Definition\nobreakspace 17.1.6\null });
  \item $B_r$ avoids $E_\sigma$ over $Q_{r,\sigma}$ with margin $1$ (\lk{definition.19.1.9}{Definition\nobreakspace 19.1.9\null }).
\end{enumerate}
For $m=0$ there are no conditions.
Suppose that $0\leq m\leq k$.

Choose $B_m=\prod_{i=1}^n[-M_{m,i},M_{m,i}]$ with $M_{m,i}>3$ and, if $m>0$, $B_{m-1}^{+2}\boxin B_m$.
We can moreover require avoidance at $Q_{m,\sigma}$ with margin $2$.
Indeed, choose the radii in the order $i=n,\ldots,1$.
In the row $\Row_m^k\times P_\sigma$, the inverse image of
\[
  \prod_{j>i}[-M_{m,j}-2,M_{m,j}+2]\times Q_{m,\sigma}
\]
under $(\last_{n-i},\pr_{\Row_m^k\times P_\sigma})$ on the relative $(n-i)$-skeleton is compact by \lk{section*.1507}{Definition\nobreakspace 13.6.4\null \nobreakspace\textup{{\textup  {(2)}}\null }}; for $i=n$, the empty product is a point.
Take $M_{m,i}$ so large that $\abs{x_i}<M_{m,i}-2$ on all these compact sets for the nondegenerate $\sigma$, and that the size and nesting requirements hold.
Empty sets impose no bound.

\emph{Retiming.}
Let $A_i$ be the compact regions of \lk{section*.2309}{Construction\nobreakspace 19.1.12\null \nobreakspace\textup{{\textup  {(1)}}\null }} for $B_m$, and put $T_0=1$ and $T_{k+1}=0$ in the cumulative coordinates of \lk{convention.13.4.3}{Convention\nobreakspace 13.4.3\null }.
The set
\[
  E_\sigma^{\leq n-i}\cap(A_i\times\Delta^k\times P_\sigma)
\]
is closed in the displayed compact product by \lk{lemma.13.4.46}{Lemma\nobreakspace 13.4.46\null }, hence compact.
It misses the vertex $e_m$ in the directed variable, since on $A_i$ we have $\abs{x_i}\geq M_{m,i}-1$ and $\abs{x_j}\leq M_{m,j}+2$ for $j>i$.
As $\max\{1-T_m,T_{m+1}\}$ vanishes exactly at $e_m$, choose $0<\delta_m<\tfrac18$ such that this maximum exceeds $2\delta_m$ on all these sets, for the finitely many $i$ and nondegenerate $\sigma$; if all of them are empty, every such $\delta_m$ works.

Take $\lambda_i=1$ for $0\leq i\leq m$ and $\lambda_i=\delta_m$ for $m<i\leq k$, and pull back along $(t,u,s)\mapsto(b_{\lambda,s}(t),u)$, using \lk{construction.13.5.14}{Construction\nobreakspace 13.5.14\null }.
These nonincreasing positive weights give a row-preserving PL homotopy from the identity to $e_\lambda$ by \lk{lemma.13.5.15}{Lemma\nobreakspace 13.5.15\null }.
It is independent of $u$, hence gives a simplicial homotopy as above.
It fixes the face $\Delta^{[0,m]}$ pointwise and leaves $T_1,\ldots,T_m$ unchanged (\lk{section*.1496}{Lemma\nobreakspace 13.5.15\null \nobreakspace\textup{{\textup  {(ii)}}\null }}).
Thus it fixes $e_r$ and sends $F_r=\{T_r=1\}$ into itself for $r\leq m$, so the earlier conditions persist, as does the margin $2$ at $e_m$.
Write $H_\sigma$ for the endpoint.
As $T_m$ is fixed and $T_{m+1}(e_\lambda(t))\leq\delta_m$, we have
\[
  H_\sigma^{\leq n-i}\cap\bigl(A_i\times\{T_m\geq1-2\delta_m\}\times P_\sigma\bigr)=\varnothing\qquad(1\leq i\leq n).
\]
When $m=k$, the homotopy is constant, also for $k=0$.

\emph{Collaring.}
Apply \lk{lemma.19.1.14}{Lemma\nobreakspace 19.1.14\null } to $H_\sigma$ with $B_m$, $\delta_m$, $\delta=\tfrac18$, and $\epsilon=\tfrac{1}{256}<\tfrac{\delta}{16}$.
The preceding disjointness gives its avoidance hypothesis, and the box radii exceed $3$, so the opposite facets are separated by more than $8\delta$, as required in \lk{construction.19.1.12}{Construction\nobreakspace 19.1.12\null }.
Each $H_\sigma$ has some finite slope bound by \lk{notation.24.1.13}{Notation\nobreakspace 24.1.13\null }.
The homotopy is tame and commutes with external base change by \lk{lemma.24.4.46}{Lemma\nobreakspace 24.4.46\null }; denote its endpoint by $E'_\sigma$.
By \lk{section*.2318}{Lemma\nobreakspace 19.1.14\null \nobreakspace\textup{{\textup  {(iii)}}\null }}, $B_m$ has width $\epsilon$ over $\{T_m\geq1-\delta_m\}\times P_\sigma$, which contains $F_m\times P_\sigma$.
For $r<m$, the collar regions of $B_r$ of width $\epsilon$ lie in $B_{m-1}^{+2}$, at distance greater than $\delta$ from $\partial B_m$, and $T_m(e_r)=0$.
Hence the old collars, and the entire families at the old vertices, are unchanged by \lk{section*.2316}{Lemma\nobreakspace 19.1.14\null \nobreakspace\textup{{\textup  {(i)}}\null }}.

If $(x,e_m,u)$ belongs to the relative $(n-i)$-skeleton of $E'_\sigma$, then $(z,e_m,u)$ with $z=G_1(x,e_m)$ belongs to the relative $(n-i)$-skeleton of $H_\sigma$, by \lk{lemma.18.1.19}{Lemma\nobreakspace 18.1.19\null } at the endpoint and \lk{section*.2320}{Lemma\nobreakspace 19.1.14\null \nobreakspace\textup{{\textup  {(iv)}}\null }\nobreakspace\textup{{\textup  {(a)}}\null }}.
By \lk{section*.2312}{Lemma\nobreakspace 19.1.13\null \nobreakspace\textup{{\textup  {(i)}}\null }}, $\norm{z-x}_\infty<2\epsilon<1$.
Thus $\abs{x_i}\geq M_{m,i}-1$ and $\abs{x_j}\leq M_{m,j}+1$ for $j>i$ would give $\abs{z_i}>M_{m,i}-2$ and $\abs{z_j}<M_{m,j}+2$ for $j>i$, contrary to the margin $2$ for $H_\sigma$.
This gives the margin $1$ for $E'_\sigma$ and completes the induction.

\emph{The lift.}
Let $E_\sigma$ now denote the final family, and $\mathbf B=(B_0\boxin\cdots\boxin B_k)$ the constant chain.
Fix $0\leq r\leq k$.
Over $F_r\times P_\sigma$, the family is flagged-stratified by \lk{section*.1550}{Theorem\nobreakspace 13.9.1\null \nobreakspace\textup{{\textup  {(i)}}\null }}.
All $B_j$ with $j\leq r$ have the common width $\epsilon$ there, since $F_r\subseteq F_j$.
Hence \lk{section*.2089}{Lemma\nobreakspace 17.1.29\null \nobreakspace\textup{{\textup  {(ii)}}\null }} puts the initial chain through $B_r$, together with the \emph{face-refined} restriction of this family to $B_r$, in $(\sNest_{k-r,r})_p$.
This is~\lk{section*.2327}{Definition\nobreakspace 19.2.1\null \nobreakspace\textup{\textup  {(S-Box)}\null }}.

Let $\phi$ be a chart lifting $\mathbf B$ (\lk{construction.17.1.15}{Construction\nobreakspace 17.1.15\null }).
Its slope-one extension $\widehat\phi$ is a PL flag automorphism (\lk{lemma.17.1.19}{Lemma\nobreakspace 17.1.19\null }), so the relative skeleta of $\widehat\phi^*E_\sigma$ are the inverse images of those of $E_\sigma$ by \lk{lemma.18.1.13}{Lemma\nobreakspace 18.1.13\null }.
By \lk{section*.2086}{Lemma\nobreakspace 17.1.28\null \nobreakspace\textup{{\textup  {(ii)}}\null }} and \lk{lemma.17.1.10}{Lemma\nobreakspace 17.1.10\null }, $D_{r+1}$ has some two-sided normal collar width $h>0$ in this pullback over $F_r\times P_\sigma$.
Write $g_i(-,u)$ for the increasing coordinate functions of the extension.
They have a common Lipschitz bound $L\geq1$ in the spatial variable, by the finitely many affine pieces on $[-k-1,k+1]\times P_\sigma$ and the slope one outside (\lk{construction.17.1.18}{Construction\nobreakspace 17.1.18\null }).
Put $a=\min\{h,1/(2L)\}$.
Since $g_i(\pm(r+1),u)=\pm M_{r,i}$, monotonicity and the Lipschitz bound give
\begin{equations*}[c]
  \abs{y_i}\geq r+1-a\ \Longrightarrow\ \abs{g_i(y_i,u)}\geq M_{r,i}-La,\\
  \abs{y_j}\leq r+1+a\ \Longrightarrow\ \abs{g_j(y_j,u)}\leq M_{r,j}+La.
\end{equations*}
Thus a violation of avoidance with margin $a$ at $e_r$ in the chart would violate the margin $1$ there for $E_\sigma$, using the second implication for every $j>i$.
This proves~\textup{(S-Esc-avoid)} in every chart.

Consequently, $\sigma\mapsto(\mathbf B,E_\sigma)$ is a simplicial map $K\to\CoreCh_k^{\mathrm{avoid,tame}}$ (\lk{definition.24.4.34}{Definition\nobreakspace 24.4.34\null }, \lk{lemma.24.4.35}{Lemma\nobreakspace 24.4.35\null }), since the boxes are constant and the endpoint families commute with external operators.
Realization preserves products by \lk{proposition.A.9.8}{Proposition\nobreakspace A.9.8\null }.
Concatenating the realized homotopies and precomposing with $S^\ell\to\abs K$ gives the required free homotopy, so $\iota_k$ is a weak homotopy equivalence by \lk{lemma.24.4.1}{Lemma\nobreakspace 24.4.1\null }.
The inclusions commute strictly with the directed operators by \lk{section*.2745}{Lemma\nobreakspace 24.2.24\null \nobreakspace\textup{{\textup  {(ii)}}\null }}, and with stabilization by \lk{lemma.24.3.1}{Lemma\nobreakspace 24.3.1\null }, since both routes take $X$ to $X\times\R$ with the new coordinate last.
These equalities persist after external realization (\lk{notation.24.2.25}{Notation\nobreakspace 24.2.25\null }).
\end{proof}

\section{The geometric Gray product}\label{sec:gnerve-geometric-gray}

Composing the fixed-frame equivalences of \lk{theorem.24.2.41}{Theorem\nobreakspace 24.2.41\null } with the tame escape equivalence $\iota$ (\lk{theorem.24.4.47}{Theorem\nobreakspace 24.4.47\null }) gives equivalences $\Phi_A\colon\Past_{\mathrm{alt}}^+(\R^n)\to\PastR[+]{n}$ forming a single contractible path component $\mathrm{Equiv}^{\mathrm{pos}}_n$ (\lk{proposition.24.5.2}{Proposition\nobreakspace 24.5.2\null }).
The stable positive equivalence of \lk{lemma.24.5.6}{Lemma\nobreakspace 24.5.6\null } transports the strict stable alternating monoid to \(\PastR[+]{\omega}\) (\lk{construction.24.5.7}{Construction\nobreakspace 24.5.7\null }).
The fixed-frame spans of \lk{lemma.24.5.8}{Lemma\nobreakspace 24.5.8\null } compute the product.

\begin{proposition}[Simplicial-space presentation of monoidal $\infty$-categories]
\label{prop:gnerve-ha-monoid-objects}
Let $G[\bullet]$ be a simplicial object in simplicial spaces such that $G[0]$ is levelwise weakly contractible, $G[1]$ is levelwise weakly equivalent to a complete Segal space, and every spine map $G[r]\to(G[1])^r$ ($r\geq0$) is a levelwise weak homotopy equivalence.
Then $G[\bullet]$ presents a monoidal $\infty$-category with underlying $\infty$-category $G[1]$.
Moreover, a simplicial map between two such objects presents a strong monoidal functor, and a levelwise weak homotopy equivalence between them presents an equivalence of monoidal $\infty$-categories.
\end{proposition}
\begin{proof}[prf:gnerve-ha-monoid-objects]
For $\cC=\CatInf$ with its cartesian structure, $\mathrm{Assoc}$-monoids are the functors classifying monoidal $\infty$-categories (\cite[{Example~2.4.2.4, p.~293}]{Lur17}), and $\Alg_{\mathrm{Assoc}}(\CatInf)\simeq\mathrm{Mon}_{\mathrm{Assoc}}(\CatInf)$ (\cite[{Proposition~2.4.2.5, p.~293}]{Lur17}) is the $\infty$-category of monoidal $\infty$-categories and monoidal functors (\cite[{Remark~2.4.2.6, p.~294}]{Lur17}).
Complete Segal spaces present $\CatInf$ as a full subcategory of simplicial objects in $\mathcal S$ (\lk{theorem.A.3.7}{Theorem\nobreakspace A.3.7\null }), closed under finite products since the Segal and completeness conditions are preserved by products.
Each $G[r]$ represents an object of that full subcategory by the hypotheses on $G[1]$ and the spine maps.
By \lk{proposition.A.7.1}{Proposition\nobreakspace A.7.1\null }, $G[\bullet]$ therefore presents a monoid object of $\CatInf$ with underlying $\infty$-category $G[1]$.
Simplicial maps present morphisms of monoid objects, and levelwise weak homotopy equivalences present equivalences of monoid objects because equivalences of simplicial objects are detected degreewise.
\end{proof}

\begin{proposition}[Contractible component of positive frame equivalences]
\label{prop:gnerve-pascal-comparison-component}
Let $n\geq0$, and let $\iota\colon\Past_{\mathrm{tame}}^+(\FlagR{n})\to\PastR[+]{n}$ be the inclusion of \lk{theorem.24.4.47}{Theorem\nobreakspace 24.4.47\null } (\lk{notation.24.2.25}{Notation\nobreakspace 24.2.25\null }).
For every $A\in\mathrm{GL}^{>0}(\FlagR{n},\R^n)$ (\lk{definition.24.2.3}{Definition\nobreakspace 24.2.3\null }), the composite
\[
  \Phi_A:=\iota\circ A^{-1}\colon\Past_{\mathrm{alt}}^+(\R^n)\longrightarrow\PastR[+]{n}
\]
is a levelwise weak homotopy equivalence of simplicial spaces and presents an equivalence of $\infty$-categories.
All equivalences $\Phi_A$ ($A\in\mathrm{GL}^{>0}(\FlagR{n},\R^n)$) lie in a single path component $\mathrm{Equiv}^{\mathrm{pos}}_n\subseteq\mathrm{Equiv}(\Past_{\mathrm{alt}}^+(\R^n),\PastR[+]{n})$, and $\mathrm{Equiv}^{\mathrm{pos}}_n$ is contractible.
\end{proposition}
\begin{proof}[prf:gnerve-pascal-comparison-component]
\emph{Step~1: $\Phi_A$ is a levelwise weak equivalence presenting an equivalence.}
For every $A\in\mathrm{GL}^{>0}(\FlagR{n},\R^n)$ and every $k\geq0$, both $A^{-1}\colon\Past_{\mathrm{alt}}^+(\R^n)_k\to\Past_{\mathrm{tame}}^+(\FlagR{n})_k$ (\lk{theorem.24.2.41}{Theorem\nobreakspace 24.2.41\null }) and $\iota_k\colon\Past_{\mathrm{tame}}^+(\FlagR{n})_k\to\PastR[+]{n}_k$ (\lk{theorem.24.4.47}{Theorem\nobreakspace 24.4.47\null }) are weak homotopy equivalences.
Thus $\Phi_A=\iota\circ A^{-1}$ is a levelwise weak homotopy equivalence of simplicial spaces into the complete Segal space $\PastR[+]{n}$ (\lk{theorem.19.7.2}{Theorem\nobreakspace 19.7.2\null }), so $\Past_{\mathrm{alt}}^+(\R^n)$ presents an $\infty$-category and $\Phi_A$ presents an equivalence in $\CatInf$ (\lk{theorem.A.3.7}{Theorem\nobreakspace A.3.7\null }).

\emph{Step~2: every two $\Phi_A$, $\Phi_{A'}$ lie in one path component.}
Fix $A,A'\in\mathrm{GL}^{>0}(\FlagR{n},\R^n)$.
By \lk{theorem.24.2.41}{Theorem\nobreakspace 24.2.41\null }, the maps $A^{-1}$ and $(A')^{-1}$ are connected by a finite zigzag of simplicial homotopies in the external parameter, natural in directed degree $k\geq0$.
Because geometric realization preserves finite products (\lk{proposition.A.9.8}{Proposition\nobreakspace A.9.8\null }), realizing these homotopies and postcomposing with $\iota$ yields a zigzag of maps $\Past_{\mathrm{alt}}^+(\R^n)\times[0,1]\to\PastR[+]{n}$ of simplicial spaces, with the interval factor constant in $k$, joining $\Phi_A$ to $\Phi_{A'}$.
Since $\mathrm{Equiv}(\Past_{\mathrm{alt}}^+(\R^n),\PastR[+]{n})$ is a union of path components of $\Map_{\CatInf}(\Past_{\mathrm{alt}}^+(\R^n),\PastR[+]{n})$, the equivalences $\Phi_A$ and $\Phi_{A'}$ lie in the same path component of $\mathrm{Equiv}(\Past_{\mathrm{alt}}^+(\R^n),\PastR[+]{n})$.

\emph{Step~3: this component is contractible.}
Fix $A_0\in\mathrm{GL}^{>0}(\FlagR{n},\R^n)$, which is nonempty by \lk{section*.2739}{Lemma\nobreakspace 24.2.21\null \nobreakspace\textup{{\textup  {(i)}}\null }}.
The equivalences $\Phi_A$ lie in the path component $\mathrm{Equiv}^{\mathrm{pos}}_n$ of $\Phi_{A_0}$.
Precomposition with $\Phi_{A_0}$ defines an equivalence of spaces
\[
  \Aut_{\CatInf}\bigl(\PastR[+]{n}\bigr)
  \xrightarrow{\;\simeq\;}
  \mathrm{Equiv}\bigl(\Past_{\mathrm{alt}}^+(\R^n),\,\PastR[+]{n}\bigr)
\]
sending $\id_{\PastR[+]{n}}$ to $\Phi_{A_0}$.
The union of components $\Aut^{\Inert}_\Theta(\Mol_n^+)\subseteq\Aut_{\CatInf}(\Mol_n^+)$ contains the identity (\lk{notation.23.1.2}{Notation\nobreakspace 23.1.2\null }) and is discrete by \lk{theorem.23.1.6}{Theorem\nobreakspace 23.1.6\null }, so the identity component of $\Aut_{\CatInf}(\Mol_n^+)\simeq\Aut_{\CatInf}(\PastR[+]{n})$ (\lk{theorem.19.7.2}{Theorem\nobreakspace 19.7.2\null }) is contractible.
Therefore $\mathrm{Equiv}^{\mathrm{pos}}_n$ is contractible.
\end{proof}

\begin{remark}[Orientation and coordinate reflections]
\label{rem:gnerve-orientation-convention}
For every $n\geq1$, choose $\Phi_A\in\mathrm{Equiv}^{\mathrm{pos}}_n$ by \lk{proposition.24.5.2}{Proposition\nobreakspace 24.5.2\null }.
The map $\alpha\mapsto\alpha\circ\Phi_A$ identifies $\Aut_{\CatInf}(\PastR[+]{n})$ with
\[
\mathrm{Equiv}(\Past_{\mathrm{alt}}^+(\R^n),\PastR[+]{n}).
\]
By \lk{section*.2679}{Theorem\nobreakspace 23.3.22\null \nobreakspace\textup{{\textup  {(iii)}}\null }}, this automorphism space is the discrete group $(\Z/2)^n$ generated by the coordinate reflections of $\FlagR{n}$.
The reflections therefore act freely and transitively on the $2^n$ contractible components.
Positivity of initial-column minors selects $\mathrm{Equiv}^{\mathrm{pos}}_n$ (\lk{proposition.24.2.17}{Proposition\nobreakspace 24.2.17\null }).
The odd and even cell reversals lift to the stable tensor by \lk{corollary.25.7.5}{Corollary\nobreakspace 25.7.5\null }.
\end{remark}

\begin{notation}[Stable escaping pasting diagrams and stable molecules]
\label{not:gnerve-stable}
Write $\PastR[+]{\omega}=\colim_n\PastR[+]{n}$ for the sequential colimit along the stabilization maps $X\mapsto X\times\R$.
Write $S_n\colon\PastR[+]{n}\to\PastR[+]{\omega}$ for the colimit inclusion.
Write $\Mol_\omega^+=\colim_n\Mol_n^+$ for the sequential colimit along the identity extensions $J_{n-1}^n\colon\Mol_{n-1}^+\hookrightarrow\Mol_n^+$ (\lk{definition.8.2.38}{Definition\nobreakspace 8.2.38\null }).
\end{notation}

\begin{corollary}[Stabilization of escaping pasting diagrams]
\label{cor:gnerve-stable}
The stabilized strict monoid $\Past_{\mathrm{alt}}^+(\R^\omega)$ of \lk{proposition.24.3.13}{Proposition\nobreakspace 24.3.13\null }, with unit $\GlobeR{0}{0}$, is levelwise weakly equivalent, by a zigzag natural in $k\geq0$, to $\PastR[+]{\omega}$ (\lk{notation.24.5.4}{Notation\nobreakspace 24.5.4\null }).
\end{corollary}
\begin{proof}[prf:gnerve-stable]
For each $k\geq0$, the stabilization maps $X\mapsto X\times\R$ are monomorphisms of simplicial sets (\lk{lemma.24.3.1}{Lemma\nobreakspace 24.3.1\null }).
Because $\iota_k\colon\Past_{\mathrm{tame}}^+(\FlagR{n})_k\xrightarrow{\simeq}\PastR[+]{n}_k$ commutes strictly with $X\mapsto X\times\R$ (\lk{theorem.24.4.47}{Theorem\nobreakspace 24.4.47\null }), \lk{proposition.A.9.2}{Proposition\nobreakspace A.9.2\null }, \lk{proposition.A.9.8}{Proposition\nobreakspace A.9.8\null }, and \lk{proposition.A.9.9}{Proposition\nobreakspace A.9.9\null } show that it induces a weak homotopy equivalence $\colim_n\Past_{\mathrm{tame}}^+(\FlagR{n})_k\xrightarrow{\simeq}\colim_n\PastR[+]{n}_k$ natural in $k$.
Concatenating with \lk{theorem.24.3.14}{Theorem\nobreakspace 24.3.14\null } proves the claim.
\end{proof}

\subsection{The product on stable escaping diagrams}
\label{subsec:gnerve-stable-geometric-product}

\begin{lemma}[The positive equivalence component of stable pasting diagrams]
\label{lem:gray-direct-past-omega-component}
Let $\Past_{\mathrm{alt}}^+(\R^\omega)$ be the strict monoid in simplicial spaces of \lk{proposition.24.3.13}{Proposition\nobreakspace 24.3.13\null }, and let $\Phi_\infty\colon\Past_{\mathrm{alt}}^+(\R^\omega)\xrightarrow{\simeq}\PastR[+]{\omega}$ be the equivalence of $\infty$-categories presented by the levelwise weak homotopy equivalence zigzag of \lk{corollary.24.5.5}{Corollary\nobreakspace 24.5.5\null } (using that $\PastR[+]{\omega}\simeq\Mol_\omega^+$ is a complete Segal space by \lk{section*.2927}{Proposition\nobreakspace 25.2.7\null \nobreakspace\textup{{\textup  {(ii)}}\null }} and \lk{theorem.A.3.7}{Theorem\nobreakspace A.3.7\null }).
Then:
\begin{enumerate}[label=\textup{(\roman*)}]
  \item\ilb{item:gray-direct-past-omega-aut}
    The identity component $\Aut_{\CatInf}(\PastR[+]{\omega})_{\id}$ is contractible; consequently, the path component $\mathrm{Equiv}^{\mathrm{pos}}_\omega\subseteq\mathrm{Equiv}(\Past_{\mathrm{alt}}^+(\R^\omega),\PastR[+]{\omega})$ containing $\Phi_\infty$ is contractible.
  \item\ilb{item:gray-direct-past-omega-transport}
    The simplicial bar construction $\operatorname{Bar}_\bullet\Past_{\mathrm{alt}}^+(\R^\omega)$ presents a monoid object $M_{\mathrm{alt}}^\omega\in\mathsf{Mon}(\CatInf)$ with underlying $\infty$-category $\Past_{\mathrm{alt}}^+(\R^\omega)$ and unit $\GlobeR{0}{0}$, and the space $\mathcal T_\omega^{\mathrm{pos}}$ of pairs $(M,\tilde e)$ consisting of a monoid object $M\in\mathsf{Mon}(\CatInf)$ with underlying $\infty$-category $\PastR[+]{\omega}$ and a monoidal equivalence $\tilde e\colon M_{\mathrm{alt}}^\omega\xrightarrow{\simeq}M$ whose underlying equivalence $\tilde e_1$ lies in $\mathrm{Equiv}^{\mathrm{pos}}_\omega$ is contractible.
\end{enumerate}
\end{lemma}
\begin{proof}[prf:gray-direct-past-omega-component]
\emph{Assertion~\lk{section*.2909}{\textup{{\textup  {(i)}}\null }}.}
By \lk{proposition.25.2.7}{Proposition\nobreakspace 25.2.7\null }, $\PastR[+]{\omega}\simeq\Mol_\omega^+=\colim_{n\in\N}\Mol_n^+$ with fully faithful colimit inclusions $S_n\colon\Mol_n^+\hookrightarrow\Mol_\omega^+$.
Hence $\Fun(\Mol_\omega^+,\Mol_\omega^+)\simeq\lim_{n\in\N^{\op}}\Fun(\Mol_n^+,\Mol_\omega^+)$, and taking automorphisms of $\id_{\Mol_\omega^+}$ (restricting in dimension $n$ to $S_n$) gives
\begin{align*}
  \Omega_{\id}\Aut_{\CatInf}\bigl(\PastR[+]{\omega}\bigr)
  &\simeq
  \Aut_{\Fun(\Mol_\omega^+,\Mol_\omega^+)}(\id_{\Mol_\omega^+})\\
  &\simeq
  \lim_{n\in\N^{\op}}\Aut_{\Fun(\Mol_n^+,\Mol_\omega^+)}(S_n)\\
  &\simeq
  \lim_{n\in\N^{\op}}\Aut_{\Fun(\Mol_n^+,\Mol_n^+)}(\id_{\Mol_n^+}),
\end{align*}
where the last equivalence uses full faithfulness of $S_n$.
For every $n\geq0$, the identity component of $\Aut_{\CatInf}(\Mol_n^+)$ lies in the discrete union of components $\Aut^{\Inert}_\Theta(\Mol_n^+)$ (\lk{notation.23.1.2}{Notation\nobreakspace 23.1.2\null }, \lk{theorem.23.1.6}{Theorem\nobreakspace 23.1.6\null }), so $\Aut_{\Fun(\Mol_n^+,\Mol_n^+)}(\id_{\Mol_n^+})\simeq\Omega_{\id}\Aut_{\CatInf}(\Mol_n^+)\simeq\ast$.
Therefore $\Omega_{\id}\Aut_{\CatInf}(\PastR[+]{\omega})\simeq\lim_{n\in\N^{\op}}\ast\simeq\ast$, so the connected space $\Aut_{\CatInf}(\PastR[+]{\omega})_{\id}$ is contractible.
Precomposition with $\Phi_\infty$ identifies $\mathrm{Equiv}(\Past_{\mathrm{alt}}^+(\R^\omega),\PastR[+]{\omega})\simeq\Aut_{\CatInf}(\PastR[+]{\omega})$ sending $\id$ to $\Phi_\infty$, so $\mathrm{Equiv}^{\mathrm{pos}}_\omega$ is contractible.

\emph{Assertion~\lk{section*.2910}{\textup{{\textup  {(ii)}}\null }}.}
Because $\Past_{\mathrm{alt}}^+(\R^\omega)$ is a strict monoid in simplicial spaces (\lk{proposition.24.3.13}{Proposition\nobreakspace 24.3.13\null }) levelwise weakly equivalent to the complete Segal space $\PastR[+]{\omega}$ (\lk{corollary.24.5.5}{Corollary\nobreakspace 24.5.5\null }, \lk{section*.2927}{Proposition\nobreakspace 25.2.7\null \nobreakspace\textup{{\textup  {(ii)}}\null }}), $\operatorname{Bar}_\bullet\Past_{\mathrm{alt}}^+(\R^\omega)$ satisfies \lk{proposition.24.5.1}{Proposition\nobreakspace 24.5.1\null } and presents a monoid object $M_{\mathrm{alt}}^\omega\in\mathsf{Mon}(\CatInf)$ with underlying $\infty$-category $\Past_{\mathrm{alt}}^+(\R^\omega)$ and unit $\GlobeR{0}{0}$.
Let $U\colon\mathsf{Mon}(\CatInf)^{\simeq}\to\CatInf^{\simeq}$ be the forgetful map on maximal subgroupoids, and let $P\simeq\ast$ be the space of equivalences in $\mathsf{Mon}(\CatInf)^{\simeq}$ with source $M_{\mathrm{alt}}^\omega$, mapping to $\mathsf{Mon}(\CatInf)^{\simeq}$ by the target.
Pasting the two homotopy pullback squares
\[
  \dg{204}{245.63812pt}{45.52078pt}{45.52078pt}
\]
identifies the space $\mathcal T_\omega$ of pairs $(M,\tilde e)$ with $\{\PastR[+]{\omega}\}\times_{\CatInf^{\simeq}}\{\Past_{\mathrm{alt}}^+(\R^\omega)\}\simeq\mathrm{Equiv}(\Past_{\mathrm{alt}}^+(\R^\omega),\PastR[+]{\omega})$ via $(M,\tilde e)\mapsto\tilde e_1$.
Hence the preimage $\mathcal T_\omega^{\mathrm{pos}}$ of the contractible component $\mathrm{Equiv}^{\mathrm{pos}}_\omega$ is contractible.
\end{proof}

\begin{construction}[The stable geometric Gray product]
\label{con:gray-direct-past-omega}
Choose $(M,\tilde e)\in\mathcal T_\omega^{\mathrm{pos}}$ of \lk{section*.2910}{Lemma\nobreakspace 24.5.6\null \nobreakspace\textup{{\textup  {(ii)}}\null }}.
Write $\otimes^{\mathrm{geo}}$ for the product of $M$ on $\PastR[+]{\omega}$.
Its unit is $\GlobeR{0}{0}$.
\end{construction}

\begin{lemma}[Fixed-frame spans for the stable Gray product]
\label{lem:gray-fixed-stage-spans}
Fix $r\geq0$ and dimensions $a_1,\ldots,a_r$ with sum $N$.
Choose flag-positive frames $A_i$ in dimension $a_i$ and $A$ in dimension $N$, and let $\Phi_{A_i}$ and $\Phi_A$ be the comparisons of \lk{proposition.24.5.2}{Proposition\nobreakspace 24.5.2\null }.
The multiplication of \lk{construction.24.5.7}{Construction\nobreakspace 24.5.7\null } restricted along $\prod_i S_{a_i}$ is presented by the diagram
\[
 \prod_i\PastR[+]{a_i}
 \xleftarrow[\simeq]{\prod_i\Phi_{A_i}}
 \prod_i\Past_{\mathrm{alt}}^+(\R^{a_i})
 \xrightarrow{\otimes}
 \Past_{\mathrm{alt}}^+(\R^N)
 \xrightarrow{S_N\Phi_A}\PastR[+]{\omega}.
\]
In particular, the model span is strictly natural in both simplicial directions before passing to the associated functors.
\end{lemma}
\begin{proof}[prf:gray-fixed-stage-spans]
For each $m\geq0$, write $P_m=\Past_{\mathrm{alt}}^+(\R^m)$ and let $c_m\colon P_m\to P_\omega$ be the constant-chain inclusion into $P_\omega=\Past_{\mathrm{alt}}^+(\R^\omega)$.
The strict multiplication of \lk{proposition.24.3.13}{Proposition\nobreakspace 24.3.13\null } satisfies
\[
  \otimes_\omega\circ\prod_i c_{a_i}=c_N\circ\otimes.
\]
Since $\tilde e$ is monoidal, this equality gives an equivalence of functors from $\prod_i P_{a_i}$,
\[
  \otimes^{\mathrm{geo}}\circ\prod_i(\tilde e_1c_{a_i})
  \simeq \tilde e_1c_N\circ\otimes.
\]

Restrict the chosen path $\tilde e_1\simeq\Phi_\infty$ along each $c_m$. The stabilized Pascal comparison (\lk{theorem.24.3.14}{Theorem\nobreakspace 24.3.14\null }, \lk{corollary.24.5.5}{Corollary\nobreakspace 24.5.5\null }) identifies $\Phi_\infty c_m$ with $S_m\Phi_{\Pasc_m}$.
For each flag-positive frame $B$ in dimension $m$, contractibility in \lk{proposition.24.5.2}{Proposition\nobreakspace 24.5.2\null } gives $S_m\Phi_{\Pasc_m}\simeq S_m\Phi_B$.
Substituting these identifications at all inputs and the output gives the stated span.
The frame maps commute with base change by \lk{lemma.24.2.24}{Lemma\nobreakspace 24.2.24\null }; the product commutes with base change by \lk{proposition.24.2.27}{Proposition\nobreakspace 24.2.27\null }.
The inclusion $S_N$ is induced by the stabilization maps of \lk{notation.24.5.4}{Notation\nobreakspace 24.5.4\null }.
\end{proof}

\begin{notation}[Adapted frame tuples and sheared products]
\label{not:gnerve-adapted-frame-data}
Let $r,k,p\geq0$, let $(a_1,\ldots,a_r)\in\Z_{\geq0}^r$, and put $N=\sum_{i=1}^r a_i$ and $B_0=\DSt{k}\times\Delta^p$.
For flag-positive linear maps $A_i\in\mathrm{GL}^{>0}(\FlagR{a_i},\R^{a_i})$ ($1\leq i\leq r$) and $A\in\mathrm{GL}^{>0}(\FlagR{N},\R^N)$ (\lk{definition.24.2.3}{Definition\nobreakspace 24.2.3\null }), we say that the frame tuple $(A_1,\ldots,A_r;A)$ is \emph{adapted} to tame escape families $X_i\in\Past_{\mathrm{tame}}^+(\FlagR{a_i}\times B_0)$ ($1\leq i\leq r$) if $A_i X_i\in\Past_{\mathrm{alt}}^+(\R^{a_i}\times B_0)$ for every $1\leq i\leq r$.
In the binary case $r=2$ with $a=a_1$, $b=a_2$, and $N=a+b$, write
\[
  M(A_1,A_2;A):=A^{-1}(A_2\oplus A_1)\in\mathrm{GL}_N(\R),
\]
abbreviated $M$ when $(A_1,A_2;A)$ is fixed, and for subsets $S\subseteq\R^a$ and $T\subseteq\R^b$, write
\[
  S\otimes_M T:=M(T\times S)=A^{-1}(A_2 T\times A_1 S)\subseteq\R^N.
\]
\end{notation}

\begin{corollary}[Adapted frames compute geometric Gray products]
\label{cor:gnerve-adapted-computation}
Let $r,k,p\geq0$, let $(a_1,\ldots,a_r)\in\Z_{\geq0}^r$, put $N=\sum_{i=1}^r a_i$ and $B_0=\DSt{k}\times\Delta^p$, and let $(A_1,\ldots,A_r;A)$ be a flag-positive frame tuple adapted to tame escape families $X_i\in\Past_{\mathrm{tame}}^+(\FlagR{a_i}\times B_0)$ ($1\leq i\leq r$) (\lk{notation.24.5.9}{Notation\nobreakspace 24.5.9\null }).
Writing $Z_i:=A_i X_i\in\Past_{\mathrm{alt}}^+(\R^{a_i}\times B_0)$, the tame escape family
\[
  A^{-1}\bigl(Z_r\times_{B_0}\cdots\times_{B_0}Z_1\bigr)\in\Past_{\mathrm{tame}}^+(\FlagR{N}\times B_0),
\]
with empty product $\GlobeR{0}{0}\times B_0$ when $r=0$, represents $S_{a_1}(X_1)\otimes^{\mathrm{geo}}\cdots\otimes^{\mathrm{geo}}S_{a_r}(X_r)$ after applying \(S_N\).
\end{corollary}
\begin{proof}[prf:gnerve-adapted-computation]
Set $Z:=Z_r\times_{B_0}\cdots\times_{B_0}Z_1$, or $Z:=\GlobeR{0}{0}\times B_0$ when $r=0$.
Then $Z\in\Past_{\mathrm{alt}}^+(\R^N\times B_0)$ (\lk{proposition.24.2.27}{Proposition\nobreakspace 24.2.27\null }, \lk{convention.24.2.7}{Convention\nobreakspace 24.2.7\null }) and $A^{-1}Z\in\Past_{\mathrm{tame}}^+(\FlagR{N}\times B_0)$ (\lk{section*.2734}{Theorem\nobreakspace 24.2.16\null \nobreakspace\textup{{\textup  {(ii)}}\null }}).
Evaluating the span of \lk{lemma.24.5.8}{Lemma\nobreakspace 24.5.8\null } on $(Z_1,\ldots,Z_r)$ gives $\prod_{i=1}^r\Phi_{A_i}(Z_i)=(X_1,\ldots,X_r)$ on the source side and $S_N\Phi_A(Z)=S_N(A^{-1}Z)$ on the target side, so $S_N(A^{-1}Z)\simeq S_{a_1}(X_1)\otimes^{\mathrm{geo}}\cdots\otimes^{\mathrm{geo}}S_{a_r}(X_r)$.
\end{proof}

\endgroup 
\begingroup 
\nn{}

\chapter{The Gray-monoidal nerve}\label{chap:gnerve}

The Gray-Monoidal Nerve Theorem (\lk{theorem.25.7.2}{Theorem\nobreakspace 25.7.2\null }) identifies the stable geometric tensor with the unique Gray tensor on \(\Mol_\omega^+\).
The uniqueness theorem (\lk{theorem.25.5.7}{Theorem\nobreakspace 25.5.7\null }) characterizes the tensor by Segal descent and its restriction to cubes.
The geometric tensor satisfies descent (\lk{theorem.25.6.4}{Theorem\nobreakspace 25.6.4\null }).
The comparison on all cube maps gives Campion's tensor after localization (\lk{corollary.25.6.29}{Corollary\nobreakspace 25.6.29\null }).
Adapted frames compute its strata and marked cells (\lk{proposition.25.7.10}{Proposition\nobreakspace 25.7.10\null }).

This chapter relies on \lk{section.A.2}{Section\nobreakspace A.2\null }, \lk{section.A.3}{Section\nobreakspace A.3\null }, \lk{section.A.7}{Section\nobreakspace A.7\null }, \lk{section.A.8}{Section\nobreakspace A.8\null }, \lk{section.A.11}{Section\nobreakspace A.11\null }, and \lk{section.A.12}{Section\nobreakspace A.12\null } of the literature appendix.

\section{Inert and active morphisms}\label{sec:gnerve-zooms-active}

The geometric Gray product preserves inert morphisms (\lk{theorem.25.1.4}{Theorem\nobreakspace 25.1.4\null }) and active morphisms (\lk{proposition.25.1.5}{Proposition\nobreakspace 25.1.5\null }) of the factorization system $(\Act,\Inert)$ of \lk{theorem.19.7.2}{Theorem\nobreakspace 19.7.2\null }.
Hence it restricts to compact pasting diagrams (\lk{corollary.25.1.6}{Corollary\nobreakspace 25.1.6\null }).

\begin{convention}[Orientation and decorations of Gray products]
\label{conv:gnerve-orientation}
We use the Steiner orientation $\partial(x\otimes y)=\partial x\otimes y+(-1)^{\deg(x)}x\otimes\partial y$, as in \lk{proposition.A.8.1}{Proposition\nobreakspace A.8.1\null }.
We write $\otimes$ when no confusion can arise, and otherwise distinguish the geometric product $\otimes^{\mathrm{geo}}$, the algebraic product $\otimes^{\mathrm{alg}}$, Campion's product $\otimes^{\mathrm{Cam}}$, and Day convolution $\otimes_{\mathrm{Day}}$.
\end{convention}

\begin{lemma}[Tame representatives of inert morphisms]
\label{lem:gnerve-inert-representative}
Let $a\geq0$.
Every inert morphism in $(\PastR[+]{a})^{\Inert}_1$ lies in the path component of a tame escape family $X\in\Past_{\mathrm{tame}}^+(\FlagR{a}\times\DSt{1})$ that is locally $T_1$-constant near $\{e_0\}$ (\lk{definition.19.5.2}{Definition\nobreakspace 19.5.2\null }).
When $a\geq1$, $X$ may moreover be chosen in $(\CoreCh_1^{\mathrm{fix,tame}})_0$ (\lk{section*.2890}{Definition\nobreakspace 24.4.34\null \nobreakspace\textup{{\textup  {(3)}}\null }}) and constant in $T_1\in[0,1]$ on $D_1\times\DSt{1}$.
\end{lemma}
\begin{proof}[prf:gnerve-inert-representative]
For $a=0$ both spaces are contractible, so assume $a\geq1$.
By \lk{theorem.19.6.1}{Theorem\nobreakspace 19.6.1\null }, \lk{definition.17.3.21}{Definition\nobreakspace 17.3.21\null }, \lk{proposition.17.1.27}{Proposition\nobreakspace 17.1.27\null }, \lk{lemma.17.3.26}{Lemma\nobreakspace 17.3.26\null }, and \lk{definition.19.3.4}{Definition\nobreakspace 19.3.4\null }, every inert morphism in $\Stair(\NestR{a})_1$ lies in the path component of the image of a fixed-cube staircase vertex $\mathbf A=(A^{(0)},A^{(1)})\in(\mathrm{St}_{1,\eta_0}^{\mathrm{fix}})_0$ for some $\eta_0\in(0,1/4)$ with constant active part $A^{(0)}=(A^{(1)}\|_{D_1})\times\DSt{1}$.
Let $X:=\operatorname{Sec}_{1,\eta_0}^{\mathrm{tame}}(\mathbf A)\in(\CoreCh_1^{\mathrm{fix,tame}})_0$, a tame escape family over $\DSt{1}$ with $\pi_{\mathrm{Stair},1}^{\mathrm{fix}}(X)=\mathbf A$ (\lk{lemma.24.4.42}{Lemma\nobreakspace 24.4.42\null }).
The core chain $((D_1\boxin D_2),X)\in(\CoreCh_1)_0$ maps to $X$ under $\pi_{\mathrm{Esc},1}$, and under $\pi_{\mathrm{Stair},1}$ it maps into the component of the image of $\mathbf A$ (\lk{lemma.19.2.10}{Lemma\nobreakspace 19.2.10\null }).
By \lk{theorem.19.6.1}{Theorem\nobreakspace 19.6.1\null }, $X$ lies in the path component of the given inert morphism.
Because $A^{(0)}$ is constant in $T_1$ and $X$ agrees with $\widehat{A^{(0)}}$ on $\{T_1=0\text{ or }\norm{y}_\infty\leq r_{\mathrm{ramp}}(T_1)\}$, where $r_{\mathrm{ramp}}(T_1)\geq 1+\tfrac18\eta>1$ for all $T_1\in(0,1]$ and $r_{\mathrm{ramp}}(w)\to+\infty$ as $w\to0^+$ (\lk{section*.2865}{Construction\nobreakspace 24.4.25\null \nobreakspace\textup{{\textup  {(1)}}\null }}, \lk{section*.2868}{Proposition\nobreakspace 24.4.26\null \nobreakspace\textup{{\textup  {(ii)}}\null }}, \lk{section*.2818}{Lemma\nobreakspace 24.4.10\null \nobreakspace\textup{{\textup  {(ii)}}\null }}), $X$ is constant in $T_1\in[0,1]$ on $D_1\times\DSt{1}$ and locally $T_1$-constant near $\{e_0\}$.
\end{proof}

\begin{lemma}[Gray products of tame families in Pascal frames]
\label{lem:gnerve-pascal-representative}
Let $a,b,k,p\geq0$, put $N=a+b$ and $B_0=\DSt{k}\times\Delta^p$, and let $X_1\in\Past_{\mathrm{tame}}^+(\FlagR{a}\times B_0)$ and $X_2\in\Past_{\mathrm{tame}}^+(\FlagR{b}\times B_0)$.
There exist $h_1\in\mathrm{Up}_a^{>0}$ and $h_2\in\mathrm{Up}_b^{>0}$ (\lk{notation.24.2.8}{Notation\nobreakspace 24.2.8\null }) such that $A_1:=\Pasc_a h_1\in\mathrm{GL}^{>0}(\FlagR{a},\R^a)$ and $A_2:=\Pasc_b h_2\in\mathrm{GL}^{>0}(\FlagR{b},\R^b)$ make $(A_1,A_2;\Pasc_N)$ adapted to $(X_1,X_2)$ (\lk{notation.24.5.9}{Notation\nobreakspace 24.5.9\null }).
With $M=\Pasc_N^{-1}(A_2\oplus A_1)\in\mathrm{GL}_N(\R)$, the tame escape family
\[
  W:=\Pasc_N^{-1}\bigl(A_2 X_2\times_{B_0} A_1 X_1\bigr)=M\bigl(X_2\times_{B_0} X_1\bigr)\in\Past_{\mathrm{tame}}^+(\FlagR{N}\times B_0)
\]
represents $S_a(X_1)\otimes^{\mathrm{geo}}S_b(X_2)$ at stage $N$.
\end{lemma}
\begin{proof}[prf:gnerve-pascal-representative]
By \lk{section*.2761}{Proposition\nobreakspace 24.2.38\null \nobreakspace\textup{{\textup  {(i)}}\null }} and \lk{lemma.24.2.36}{Lemma\nobreakspace 24.2.36\null }, there exist $h_1\in\mathrm{Up}_a^{>0}$ and $h_2\in\mathrm{Up}_b^{>0}$ such that $A_1=\Pasc_a h_1\in\mathrm{GL}^{>0}(\FlagR{a},\R^a)$ and $A_2=\Pasc_b h_2\in\mathrm{GL}^{>0}(\FlagR{b},\R^b)$ satisfy $A_1 X_1\in\Past_{\mathrm{alt}}^+(\R^a\times B_0)$ and $A_2 X_2\in\Past_{\mathrm{alt}}^+(\R^b\times B_0)$.
Since $\Pasc_N\in\mathrm{GL}^{>0}(\FlagR{N},\R^N)$ (\lk{section*.2739}{Lemma\nobreakspace 24.2.21\null \nobreakspace\textup{{\textup  {(i)}}\null }}), \lk{corollary.24.5.10}{Corollary\nobreakspace 24.5.10\null } shows that $W=\Pasc_N^{-1}(A_2 X_2\times_{B_0}A_1 X_1)=M(X_2\times_{B_0}X_1)$ lies in $\Past_{\mathrm{tame}}^+(\FlagR{N}\times B_0)$ and represents $S_a(X_1)\otimes^{\mathrm{geo}}S_b(X_2)$ at stage $N$.
\end{proof}

\needspace{9\baselineskip}
\begin{theorem}[The geometric Gray product of two inert morphisms is inert]
\label{thm:gnerve-zoom-product}
Let $a,b\geq0$ and $N=a+b$.
For \(f\in(\PastR[+]{a})^{\Inert}_1\) and \(g\in(\PastR[+]{b})^{\Inert}_1\), the product \(S_a(f)\otimes^{\mathrm{geo}}S_b(g)\) has a representative in \((\PastR[+]{N})^{\Inert}_1\) (\lk{corollary.24.5.10}{Corollary\nobreakspace 24.5.10\null }).
\end{theorem}
\begin{proof}[prf:gnerve-zoom-product]
If $a=0$ or $b=0$, then $\GlobeR{0}{0}$ is the monoidal unit and the claim holds.
Assume $a,b\geq1$.
By \lk{lemma.25.1.2}{Lemma\nobreakspace 25.1.2\null }, represent the two inert morphisms by locally $T_1$-constant tame families $X_1\in\Past_{\mathrm{tame}}^+(\FlagR{a}\times\DSt{1})$ and $X_2\in\Past_{\mathrm{tame}}^+(\FlagR{b}\times\DSt{1})$.
By \lk{lemma.25.1.3}{Lemma\nobreakspace 25.1.3\null }, choose $h_1\in\mathrm{Up}_a^{>0}$ and $h_2\in\mathrm{Up}_b^{>0}$ so that $A_1=\Pasc_a h_1$, $A_2=\Pasc_b h_2$, and $M=\Pasc_N^{-1}(A_2\oplus A_1)\in\mathrm{GL}_N(\R)$ yield a representative
\[
  W=\Pasc_N^{-1}\bigl(A_2 X_2\times_{\DSt{1}} A_1 X_1\bigr)=M\bigl(X_2\times_{\DSt{1}} X_1\bigr)\in\Past_{\mathrm{tame}}^+(\FlagR{N}\times\DSt{1})
\]
of $S_a(X_1)\otimes^{\mathrm{geo}}S_b(X_2)$ at stage $N$.

Let $K\subseteq\R^N$ be a compact subset, and choose compact boxes $K_1\subseteq\R^a$ and $K_2\subseteq\R^b$ with $M^{-1}K\subseteq K_2\times K_1$.
Because $X_1$ and $X_2$ are locally $T_1$-constant near $\{e_0\}$ (\lk{definition.19.5.2}{Definition\nobreakspace 19.5.2\null }), there exists $\varepsilon\in(0,1]$ such that, with $I_\varepsilon=\{T_1\leq\varepsilon\}$ carrying the two-stratum partition $\{\{e_0\},(0,\varepsilon]\}$,
\[
  X_1|_{K_1\times I_\varepsilon}=(X_1|_{e_0})|_{K_1}\times I_\varepsilon,
  \qquad
  X_2|_{K_2\times I_\varepsilon}=(X_2|_{e_0})|_{K_2}\times I_\varepsilon.
\]
By \lk{lemma.13.3.3}{Lemma\nobreakspace 13.3.3\null }\lk{section*.1381}{\textup{{\textup  {(i)}}\null }}--\lk{section*.1382}{\textup{{\textup  {(ii)}}\null }}, restricting $X_2\times_{\DSt{1}}X_1$ to $(K_2\times K_1)\times I_\varepsilon$ gives the identity
\[
  \bigl(X_2\times_{\DSt{1}}X_1\bigr)\big|_{(K_2\times K_1)\times I_\varepsilon}
  =\bigl((X_2|_{e_0})|_{K_2}\times(X_1|_{e_0})|_{K_1}\bigr)\times I_\varepsilon.
\]
Pulling back along $M^{-1}|_K\times\id_{I_\varepsilon}\colon K\times I_\varepsilon\to(K_2\times K_1)\times I_\varepsilon$ (\lk{lemma.13.3.3}{Lemma\nobreakspace 13.3.3\null }\lk{section*.1381}{\textup{{\textup  {(i)}}\null }}--\lk{section*.1382}{\textup{{\textup  {(ii)}}\null }}) yields the equality
\[
  W|_{K\times I_\varepsilon}=(W|_{e_0})|_K\times I_\varepsilon.
\]
Thus $W$ is locally $T_1$-constant near $\{e_0\}$ (\lk{definition.19.5.2}{Definition\nobreakspace 19.5.2\null }).
By \lk{lemma.19.5.4}{Lemma\nobreakspace 19.5.4\null } and \lk{theorem.19.6.1}{Theorem\nobreakspace 19.6.1\null }, $W$ represents an inert morphism in $\PastR[+]{N}_1$.
\end{proof}

\begin{proposition}[The geometric Gray product of two active morphisms is active]
\label{prop:gnerve-active-preservation}
Let $a,b\geq0$ and $N=a+b$.
For \(f\in(\PastR[+]{a})^{\Act}_1\) and \(g\in(\PastR[+]{b})^{\Act}_1\), the product \(S_a(f)\otimes^{\mathrm{geo}}S_b(g)\) has a representative in \((\PastR[+]{N})^{\Act}_1\) (\lk{corollary.24.5.10}{Corollary\nobreakspace 24.5.10\null }).
\end{proposition}
\begin{proof}[prf:gnerve-active-preservation]
If $a=0$ or $b=0$, then $\GlobeR{0}{0}$ is the monoidal unit and the claim holds.
Assume $a,b\geq1$.
By \lk{theorem.19.7.2}{Theorem\nobreakspace 19.7.2\null }, represent the two active morphisms by compact pasting families $X_1\in\Past(\FlagR{a}\times\DSt{1})$ and $X_2\in\Past(\FlagR{b}\times\DSt{1})$.
By \lk{proposition.24.1.10}{Proposition\nobreakspace 24.1.10\null } and \lk{corollary.24.1.15}{Corollary\nobreakspace 24.1.15\null }, $X_1$ and $X_2$ are finite polyhedral on $\R^a\times\DSt{1}$ and $\R^b\times\DSt{1}$ and lie in $\Past_{\mathrm{tame}}^+$.
By \lk{lemma.25.1.3}{Lemma\nobreakspace 25.1.3\null }, choose $h_1\in\mathrm{Up}_a^{>0}$ and $h_2\in\mathrm{Up}_b^{>0}$ so that $A_1=\Pasc_a h_1$, $A_2=\Pasc_b h_2$, $Z_1=A_1 X_1$, and $Z_2=A_2 X_2$ yield a representative
\[
  W=\Pasc_N^{-1}\bigl(Z_2\times_{\DSt{1}}Z_1\bigr)\in\Past_{\mathrm{tame}}^+(\FlagR{N}\times\DSt{1})
\]
of $S_a(X_1)\otimes^{\mathrm{geo}}S_b(X_2)$ at stage $N$.

Because $A_1$ and $A_2$ are linear isomorphisms, $Z_1$ and $Z_2$ admit finite partitions $\mathcal P_1$ and $\mathcal P_2$ into nonempty relatively open convex polyhedra refining their strata (\lk{definition.24.1.2}{Definition\nobreakspace 24.1.2\null }).
For every $Q_1\in\mathcal P_1$ and $Q_2\in\mathcal P_2$, if $Q_2\times_{\DSt{1}}Q_1$ is nonempty, then it is defined in $\R^N\times\R$ by finitely many affine equalities and strict affine inequalities, hence is a connected relatively open convex polyhedron (\lk{definition.24.1.2}{Definition\nobreakspace 24.1.2\null }); it therefore lies in a single stratum of $Z_2\times_{\DSt{1}}Z_1$.
Applying the linear isomorphism $\Pasc_N^{-1}\times\id_{\DSt{1}}$ produces a finite polyhedral refinement of $W$ on $\R^N\times\DSt{1}$ (\lk{definition.24.1.2}{Definition\nobreakspace 24.1.2\null }).
Applying \lk{proposition.24.1.9}{Proposition\nobreakspace 24.1.9\null } to $W$ over $\DSt{1}\times\Delta^0$ with $M=0$ yields an escape family over $\DSt{1}\times[0,1]$ connecting $W$ in $\PastR[+]{N}_1$ to a compact pasting family $W'\in\Past(\FlagR{N}\times\DSt{1})$.
By \lk{theorem.19.7.2}{Theorem\nobreakspace 19.7.2\null }, $W$ represents an active morphism in $(\PastR[+]{N})^{\Act}_1$.
\end{proof}

\begin{corollary}[The geometric Gray product of compact pasting diagrams]
\label{cor:gnerve-compact-gray}
Let $\PastR{\omega}:=\colim_n\PastR{n}$ be the colimit along the stabilization maps $X\mapsto X\times\R$.
The inclusions $\PastR{n}\hookrightarrow\PastR[+]{n}$ induce an equivalence $\PastR{\omega}\xrightarrow{\simeq}(\PastR[+]{\omega})^{\Act}$, and the geometric tensor restricts to a monoidal structure on $(\PastR[+]{\omega})^{\Act}$.
\end{corollary}
\begin{proof}[prf:gnerve-compact-gray]
For every $n\geq0$, $\PastR{n}\simeq(\PastR[+]{n})^{\Act}$ by \lk{theorem.19.7.2}{Theorem\nobreakspace 19.7.2\null }.
Stabilization preserves and reflects active morphisms (\lk{section*.2926}{Proposition\nobreakspace 25.2.7\null \nobreakspace\textup{{\textup  {(i)}}\null }}, \lk{section*.879}{Proposition\nobreakspace 8.2.36\null \nobreakspace\textup{{\textup  {(iii)}}\null }}).
Passing to the filtered colimit gives the first claim.

Represent two active morphisms at finite stages $a$ and $b$.
By \lk{proposition.25.1.5}{Proposition\nobreakspace 25.1.5\null }, their product has an active representative at stage $a+b$.
The unit $\GlobeR{0}{0}$ is compact.
Hence every structure operation of the tensor preserves active morphisms.
The wide subcategory $(\PastR[+]{\omega})^{\Act}$ contains every equivalence, so the monoidal structure restricts to it.
\end{proof}

\section{Stable molecules and Segal presheaves}\label{sec:gnerve-stable-molecules}

\begin{definition}[Segal presheaves on $\Mol_\omega^+$ and $\underline{\Mol}_\omega$]
\label{def:gnerve-segal-presheaves-patterns}
Write $\underline{\Mol}_\omega:=\bigcup_{n\geq0}\underline{\Mol}_n\hookrightarrow\Catn{\omega}$ (\lk{definition.5.1.1}{Definition\nobreakspace 5.1.1\null }, \lk{section*.428}{Lemma\nobreakspace 5.1.2\null \nobreakspace\textup{{\textup  {(i)}}\null }}, \lk{proposition.4.3.6}{Proposition\nobreakspace 4.3.6\null }), and recall $\Mol_\omega^+=\colim_n\Mol_n^+$ (\lk{notation.24.5.4}{Notation\nobreakspace 24.5.4\null }).
For $\mathcal P=\Mol_\omega^+$ (with $n$-dimensional levels $\mathcal P_n=\Mol_n^+$ and binary composite cocones of \lk{definition.7.4.2}{Definition\nobreakspace 7.4.2\null }) or $\mathcal P=\underline{\Mol}_\omega$ (with $n$-dimensional levels $\mathcal P_n=\underline{\Mol}_n$ and binary composite cocones of \lk{definition.5.1.3}{Definition\nobreakspace 5.1.3\null }), let
\[
  \Seg(\mathcal P)\subseteq\PSh(\mathcal P)
\]
be the full subcategory of presheaves sending the image in $\mathcal P$ of every binary composite cocone of every $\mathcal P_n$ ($n\geq0$) to a pullback square in $\Spa$.
\end{definition}

\begin{lemma}[Reflectivity of Segal presheaves on $\Mol_\omega^+$ and $\underline{\Mol}_\omega$]
\label{lem:gnerve-segal-reflective}
For $\mathcal P\in\{\Mol_\omega^+,\underline{\Mol}_\omega\}$ (\lk{definition.25.2.1}{Definition\nobreakspace 25.2.1\null }), the full subcategory $\Seg(\mathcal P)\subseteq\PSh(\mathcal P)$ is an accessible reflective localization, with left adjoint denoted $\Lseg_{\mathcal P}\colon\PSh(\mathcal P)\to\Seg(\mathcal P)$.
\end{lemma}
\begin{proof}[prf:gnerve-segal-reflective]
Let $P_0\to P_\pm\to P$ be the image in $\mathcal P$ of a binary composite cocone of some $\mathcal P_n$.
By Yoneda, a presheaf sends this cocone to a pullback square exactly when it is local for the induced map
\[
  \yo(P_-)\mathop{\amalg}_{\yo(P_0)}\yo(P_+)\longrightarrow\yo(P)
  \qquad\text{in }\PSh(\mathcal P).
\]
Each $\mathcal P_n$ is essentially small, so up to equivalence these maps form a small set.
By \cite[{Theorem~9.5.7.1, \href{https://kerodon.net/tag/06VH}{Tag\nobreakspace 06VH}}]{Lur18}, the full subcategory $\Seg(\mathcal P)$ of local objects is an accessible reflective localization of $\PSh(\mathcal P)$.
\end{proof}

\begin{proposition}[Stage realization and dimension detection]
\label{prop:gray-campion-stable-realization}
Use the successive identity extensions $J_{n-1}^n$ of \lk{proposition.8.2.36}{Proposition\nobreakspace 8.2.36\null }.
In dimension zero send the unique zero molecule to its identity extension in $\Mol_1^+$.
Their filtered colimit $\Mol_\omega^+$ is complete Segal, with the active--inert factorization system induced by the finite stages and with fully faithful structure maps $S_n$.
For Segal presheaves defined by the images of all finite binary composite cocones,
\[
 \Seg(\Mol_\omega^+)\xrightarrow{\simeq}\lim_n\Seg(\Mol_n^+)
 \xrightarrow{\simeq}\lim_n\Seg(\Theta_n)\xleftarrow{\simeq}\Seg(\Theta).
\]
Write $N_\Theta$ for the univalent inclusion, $\Luniv$ for its reflector, and $i_n$ for the inclusions of \lk{lemma.4.3.5}{Lemma\nobreakspace 4.3.5\null }.
There is a natural equivalence $\Lseg\yo S_n\simeq N_\Theta i_n\rho_n$, and realization $\rho_\omega=\Luniv\Lseg \yo$ satisfies $\rho_\omega S_n\simeq i_n\rho_n$.
A stable molecule realizes in $i_d(\Catn{d})$ exactly when it belongs to $S_d(\Mol_d^+)$. At any finite representative stage $m\geq d$, this is equivalent to having no generators above degree $d$.
In particular these data satisfy \lk{hypothesis.25.3.1}{Hypothesis\nobreakspace 25.3.1\null }.
\end{proposition}
\begin{proof}[prf:gray-campion-stable-realization]
\emph{Step~1: the complete Segal colimit and the finite cocone tests.}
All $0$-molecules are globular by \lk{lemma.3.1.18}{Lemma\nobreakspace 3.1.18\null }. The full plus category in degree zero is therefore terminal by \lk{section*.776}{Proposition\nobreakspace 7.3.15\null \nobreakspace\textup{{\textup  {(iii)}}\null }}.
The identity-extended point is globular in degree one and its endomorphism space is contractible, by \lk{section*.775}{Proposition\nobreakspace 7.3.15\null \nobreakspace\textup{{\textup  {(ii)}}\null }}.
This gives the fully faithful zero transition and its realization compatibility.
All later transitions are fully faithful and compatible with realization by \lk{proposition.8.2.36}{Proposition\nobreakspace 8.2.36\null }.

Filtered colimits of spaces commute with finite limits \cite[{Theorem~9.1.5.9, \href{https://kerodon.net/tag/05Y0}{Tag\nobreakspace 05Y0}}]{Lur18}, so the levelwise filtered colimit is Segal.
Any finite configuration of objects and maps in this union can be represented at a common stage.
Full faithfulness identifies mapping spaces between objects of that stage with the stable mapping spaces, and in particular detects equivalences between them.
Thus the stable space of equivalences is the filtered colimit of the finite spaces of equivalences, and level-zero degeneracy is an equivalence onto it (\lk{proposition.A.3.9}{Proposition\nobreakspace A.3.9\null }).
Every arrow factors at a finite stage, and a retract of an arrow is a retract at a finite stage, so both classes are closed under retracts.
The lifting space for an active arrow against an inert arrow is computed at a common stage by full faithfulness, so the two classes form an orthogonal factorization system in the colimit (\lk{definition.1.2.1}{Definition\nobreakspace 1.2.1\null }).

The construction of each binary composite cocone uses the inert images of the legs of a stacked globe (\lk{construction.7.4.1}{Construction\nobreakspace 7.4.1\null }).
Identity extension preserves these images because it preserves active--inert factorizations.
Consider a binary composite in dimension $n$ with stacked globe $W_n:=c_n\amalg_{c_i}c_n$, and put $d:=\walkingid\amalg_{c_i}\walkingid\colon W_{n+1}\to W_n$ in $\Catn{n+1}$, where dimension inclusion preserves the pushout $W_n$ (\lk{lemma.4.3.5}{Lemma\nobreakspace 4.3.5\null }).
Since $d\,\nabla_{i,n+1}=\nabla_{i,n}\,\walkingid$ (\lk{section*.67}{Proposition\nobreakspace 1.1.28\null \nobreakspace\textup{{\textup  {(iii)}}\null }\nobreakspace\textup{{\textup  {(e)}}\null }}), $d$ is a map of marked molecules from $W_{n+1}$ to the identity extension of $W_n$, hence an active map of $\Mol_{n+1}^+$.
Precomposing each leg by its active collapse $\walkingid$ does not change the inert image.
Thus the identity-extended cocone is a binary composite cocone.
Restriction therefore preserves the stagewise local presheaves.
Since presheaves on a colimit are the limit of presheaf categories, the finite cocone definition gives the first equivalence in the statement.
It also makes the stable Segal reflector a localization at the set of Yoneda maps of these cocones.

The finite restriction equivalences of \lk{corollary.7.4.8}{Corollary\nobreakspace 7.4.8\null } give the second equivalence.
Their comparison squares commute because the fully faithful globular sites in the plus categories are identified by realization with the $\Theta_n$ and identity extension on those sites is the underlying dimension inclusion (\lk{section*.776}{Proposition\nobreakspace 7.3.15\null \nobreakspace\textup{{\textup  {(iii)}}\null }}).
The third equivalence holds since $\Theta$ is the union of those sites and each spine test belongs to a finite stage.

\emph{Step~2: Segalified representables.}
For $P\in\Mol_n^+$ and $F\in\Seg(\Theta)\simeq\Seg(\Mol_\omega^+)$, the definition of the Segal reflection, Yoneda, the finite nerve calculation of \lk{corollary.7.4.10}{Corollary\nobreakspace 7.4.10\null }, and \lk{lemma.4.3.5}{Lemma\nobreakspace 4.3.5\null } give
\[
 \Map(\Lseg \yo(S_nP),F)
 \simeq F(S_nP)
 \simeq \Map\bigl(N_{\Theta_n}(\rho_nP),j_n^*F\bigr)
 \simeq \Map\bigl(t_n^*N_{\Theta_n}(\rho_nP),F\bigr).
\]
These equivalences are natural in $P$ and $F$, so identify $\Lseg \yo(S_nP)$ with the univalent nerve of $i_n\rho_nP$.
Applying $\Luniv$ gives stage realization.

\emph{Step~3: the dimension of a realized molecule.}
Suppose $\rho_\omega X\simeq i_d V$.
Choose $m\geq d$ and a representative $X_m\in\Mol_m^+$ for $X$.
By Step~2 and full faithfulness of $i_m$, its underlying category satisfies $\rho_m X_m\simeq\iota_{d,m}V$.
Write $\rho_m X_m=\Free K$ for a computad $K$.
The counit of right truncation is therefore an equivalence on $\Free K$.
By \lk{corollary.2.4.1}{Corollary\nobreakspace 2.4.1\null }, this counit is the free functor on the inclusion of the $d$-truncated computad into $K$, with its lower stages extended by empty generators (\lk{lemma.2.1.7}{Lemma\nobreakspace 2.1.7\null }).
Conservativity of the free functor (\lk{lemma.2.6.1}{Lemma\nobreakspace 2.6.1\null }) makes that inclusion an equivalence.
In particular $K$ has no generators above $d$.
By \lk{lemma.23.1.8}{Lemma\nobreakspace 23.1.8\null }, the active mark of $X_m$ is the successive identity extension of a $d$-molecule. The fully faithful plus extensions contain exactly these objects, so $X$ lies in $S_d(\Mol_d^+)$.
The reverse implication follows from Step~2 and the finite realization of identity extension; the same empty-generator extension proves the reverse claim at stage $m$.
On active categories the structure maps restrict to the identity extensions of marks (\lk{section*.878}{Proposition\nobreakspace 8.2.36\null \nobreakspace\textup{{\textup  {(ii)}}\null }}).
This supplies the active realization data as well.
\end{proof}

\begin{corollary}[Stable detection by realization]
\label{cor:gray-campion-stable-detection}
For the stable realization of \lk{proposition.25.2.3}{Proposition\nobreakspace 25.2.3\null }, the following hold.
\begin{enumerate}[label=\textup{(\roman*)}]
  \item\ilb{item:gray-campion-stable-detection-arrows}
  If $f$ belongs to a finite stage $m$, then $f$ is active, inert, or invertible exactly when its realization in that stage has the respective property.
  If $\rho_\omega f$ is equivalent to $i_d g$ for a finite arrow $g$, one can use the class of $g$ instead.
  \item\ilb{item:gray-campion-stable-detection-atoms}
  A stable molecule is represented by an atom in some finite stage exactly when its realization is $i_d A$ for the underlying category $A$ of a $d$-atom.
  \item\ilb{item:gray-campion-stable-detection-bound}
  Let $r,p\geq0$, and let $F\colon(\Mol_r^+)^{\times p}\to\Mol_\omega^+$ be a functor preserving activity in each variable.
  There exists $d\geq0$ such that for every $m\geq d$, $F$ factors through $S_m$, uniquely up to contractible choice.
\end{enumerate}
\end{corollary}
\begin{proof}[prf:gray-campion-stable-detection]
The transition functors preserve and reflect the two classes, so the first claim is the finite realization comparison of \lk{lemma.8.1.9}{Lemma\nobreakspace 8.1.9\null }.
If $\rho_\omega f\simeq i_dg$, represent $f$ at a stage $m\geq d$ and use full faithfulness of $i_m$ to identify its realization with $\iota_{d,m}g$.
Activity and inertness for this arrow are independent of ambient finite dimension (\lk{section*.97}{Lemma\nobreakspace 1.2.18\null \nobreakspace\textup{{\textup  {(i)}}\null }}, \lk{section*.94}{Lemma\nobreakspace 1.2.17\null \nobreakspace\textup{{\textup  {(ii)}}\null }}).
An arrow is invertible exactly when it is both active and inert, so invertibility is detected as well.

An atom in stage $m$ is the identity extension of a $d$-atom for some $d\leq m$ (\lk{convention.7.2.37}{Convention\nobreakspace 7.2.37\null }), so it realizes as asserted by \lk{proposition.25.2.3}{Proposition\nobreakspace 25.2.3\null }.
Conversely that proposition places a molecule realizing as $i_d A$ in stage $d$.
Its underlying category there is $A$, and its mark is equivalent to the atom mark by \lk{lemma.3.4.5}{Lemma\nobreakspace 3.4.5\null }.

For the last assertion, the image of the tuple of identity-marked $r$-globes belongs to some finite stage $d$.
Each tuple is the target of an active map from this tuple, because a mark gives the map from the identity-marked globe (\lk{definition.3.1.1}{Definition\nobreakspace 3.1.1\null }).
The images of these maps are active by the separate assumption and closure under composition.
Any active arrow out of stage $d$ has target in stage $d$: in a common finite stage, compose it with the map from the identity-extended $d$-globe and apply \lk{lemma.23.1.8}{Lemma\nobreakspace 23.1.8\null }.
The empty tuple for $p=0$ only requires the original finite representative.
For every $m\geq d$, full faithfulness of $S_m$ now gives the factorization through stage $m$, uniquely up to contractible choice.
\end{proof}

\begin{corollary}[The geometric identity coordinate]
\label{cor:gray-campion-geometric-identity-coordinate}
For every $n\geq1$, product with $\R$ in the last coordinate is a fully faithful functor $\PastR[+]{n-1}\to\PastR[+]{n}$ that corresponds under $\mol$ to the identity extension $J_{n-1}^n$ of \lk{proposition.25.2.3}{Proposition\nobreakspace 25.2.3\null }.
It induces an equivalence between the geometric and molecular stable colimits.
\end{corollary}
\begin{proof}[prf:gray-campion-geometric-identity-coordinate]
The geometric identity sieve of \lk{section*.2495}{Lemma\nobreakspace 20.6.5\null \nobreakspace\textup{{\textup  {(i)}}\null }} identifies the inert restriction of the product-line functor with all objects having no last-codimension strata.
Its active restriction agrees with the identity extension under the compact comparison (\lk{section*.2039}{Proposition\nobreakspace 16.1.11\null \nobreakspace\textup{{\textup  {(ii)}}\null }}).
In an active--inert factorization between two product diagrams, the middle diagram has no last-codimension strata: its inert map into the target induces a map from its last-codimension stratum space to the empty one of the target (\lk{section*.2498}{Definition\nobreakspace 20.6.6\null \nobreakspace\textup{{\textup  {(1)}}\null }}, \lk{section*.2488}{Corollary\nobreakspace 20.5.6\null \nobreakspace\textup{{\textup  {(i)}}\null }}).
Thus the active--inert description of maps in \lk{theorem.19.7.2}{Theorem\nobreakspace 19.7.2\null } computes the map spaces of the image using only this same collection of intermediate objects.
Full faithfulness on the two classes and the equivalence onto the image on cores give full faithfulness on all maps.

Both constructions identify their source with the full subcategory of identity-extended molecules.
For the geometric construction this follows from \lk{section*.2039}{Proposition\nobreakspace 16.1.11\null \nobreakspace\textup{{\textup  {(ii)}}\null }} on objects; for the algebraic construction it is \lk{proposition.8.2.36}{Proposition\nobreakspace 8.2.36\null } (with the point case of \lk{proposition.25.2.3}{Proposition\nobreakspace 25.2.3\null }).
Their equivalences to this common image identify their active restrictions.
Both constructions preserve the two classes of maps, and being fully faithful they reflect them, by uniqueness of active--inert factorizations.
Compose them to obtain an autoequivalence $H$ of $\Mol_n^+$ preserving and reflecting both classes, whose active restriction is equivalent to the identity.
Then $H$ fixes every object up to equivalence, so it carries the replete globular subcategory onto itself and lies in $\Aut^{\Inert}_\Theta(\Mol_n^+)$ (\lk{notation.23.1.2}{Notation\nobreakspace 23.1.2\null }).
Its restriction to $\Theta_n$ agrees with the identity on active maps, since the globular subcategory is full, so it is the identity by \lk{lemma.23.1.4}{Lemma\nobreakspace 23.1.4\null }.
By \lk{theorem.23.1.6}{Theorem\nobreakspace 23.1.6\null }, the path space from $H$ to the identity in this union of components, hence in $\Aut(\Mol_n^+)$, is contractible.
This identifies all adjacent transitions under the finite escape equivalences. These identifications give an equivalence of the sequential diagrams and hence of their colimits.
\end{proof}

\begin{definition}[{Segal presheaves on $\PastR[+]{\omega}$}]
\label{def:gnerve-stable-escaping-segal-presheaves}
Let $\Seg(\PastR[+]{\omega})\subseteq\PSh(\PastR[+]{\omega})$ be the full subcategory of presheaves $F$ such that for every $n\geq0$, the restriction $S_n^*F$ along $S_n\colon\PastR[+]{n}\to\PastR[+]{\omega}$ (\lk{notation.24.5.4}{Notation\nobreakspace 24.5.4\null }) is a Segal presheaf (\lk{definition.20.1.16}{Definition\nobreakspace 20.1.16\null }).
\end{definition}

\begin{proposition}[{Stabilization is fully faithful and $\Seg(\PastR[+]{\omega})\simeq\Seg(\Theta)$}]
\label{prop:gnerve-mol-omega}
\leavevmode
\begin{enumerate}[label=\textup{(\roman*)}]
  \item\ilb{item:gnerve-mol-omega-fully-faithful-stabilization-identity-coordinate}
  For every $n\geq1$, the stabilization map $-\times\R\colon\PastR[+]{n-1}\to\PastR[+]{n}$ is a fully faithful embedding of complete Segal spaces, corresponding under \lk{theorem.19.7.2}{Theorem\nobreakspace 19.7.2\null } to the identity extension $J_{n-1}^n\colon\Mol_{n-1}^+\hookrightarrow\Mol_n^+$ of \lk{proposition.8.2.36}{Proposition\nobreakspace 8.2.36\null }.
  \item\ilb{item:gnerve-mol-omega-stable-molecular-category-factorization-system}
  The maps $\mol\colon\PastR[+]{n}\to\Mol_n^+$ induce on colimits (\lk{notation.24.5.4}{Notation\nobreakspace 24.5.4\null }) an equivalence $\mol\colon\PastR[+]{\omega}\xrightarrow{\simeq}\Mol_\omega^+$ of complete Segal spaces with active--inert factorization systems $(\Act,\Inert)$.
  The colimit maps $S_n\colon\PastR[+]{n}\to\PastR[+]{\omega}$ and $S_n\colon\Mol_n^+\to\Mol_\omega^+$ are fully faithful.
  Write $\mathrm{res}_n\colon\Seg(\Mol_\omega^+)\to\Seg(\Mol_n^+)$, $\iota_{\Theta_n}^*\colon\Seg(\Mol_n^+)\to\Seg(\Theta_n)$ and $\mathrm{res}_\Theta\colon\Seg(\Theta)\to\lim_n\Seg(\Theta_n)$ for restriction along $S_n$, along $\Theta_n\hookrightarrow\Mol_n^+$ (\lk{section*.776}{Proposition\nobreakspace 7.3.15\null \nobreakspace\textup{{\textup  {(iii)}}\null }}) and along the inclusions $\Theta_n\hookrightarrow\Theta$.
  For the Segal presheaves of \lk{definition.25.2.6}{Definition\nobreakspace 25.2.6\null } and \lk{definition.25.2.1}{Definition\nobreakspace 25.2.1\null }, these maps are equivalences
  \[
    \Seg\bigl(\PastR[+]{\omega}\bigr)
    \xleftarrow[\,\simeq\,]{\,\mol^*\,}
    \Seg(\Mol_\omega^+)
    \xrightarrow[\,\simeq\,]{\,(\mathrm{res}_n)\,}
    \lim_n\Seg(\Mol_n^+)
    \xrightarrow[\,\simeq\,]{\,\lim_n\iota_{\Theta_n}^*\,}
    \lim_n\Seg(\Theta_n)
    \xleftarrow[\,\simeq\,]{\,\mathrm{res}_\Theta\,}
    \Seg(\Theta).
  \]
\end{enumerate}
\end{proposition}
\begin{proof}[prf:gnerve-mol-omega]
By \lk{corollary.25.2.5}{Corollary\nobreakspace 25.2.5\null }, the equivalences $\mol$ of \lk{theorem.19.7.2}{Theorem\nobreakspace 19.7.2\null } identify stabilization with the fully faithful functor $J_{n-1}^n$ (\lk{section*.877}{Proposition\nobreakspace 8.2.36\null \nobreakspace\textup{{\textup  {(i)}}\null }}).
This proves~\lk{section*.2926}{\textup{{\textup  {(i)}}\null }}, and on colimits it gives the equivalence $\mol$ together with the equivalences
\[
  \mol\circ S_n\simeq S_n\circ\mol
  \qquad(n\geq0).
\]
Completeness, full faithfulness of the maps $S_n$ and the three restriction equivalences now follow from \lk{proposition.25.2.3}{Proposition\nobreakspace 25.2.3\null }.
The factorization systems correspond because every map $\mol$ in finite dimension preserves and reflects the two classes.

It remains to compare the Segal conditions on $\PastR[+]{\omega}$ and $\Mol_\omega^+$.
Let $G\in\PSh(\Mol_\omega^+)$.
By definition, $G$ is Segal exactly when $S_n^*G\in\Seg(\Mol_n^+)$ for every $n\geq0$ (\lk{definition.7.4.2}{Definition\nobreakspace 7.4.2\null }).
Since $S_n^*\mol^*G\simeq\mol^*S_n^*G$, \lk{lemma.20.1.17}{Lemma\nobreakspace 20.1.17\null } shows that this holds exactly when $S_n^*\mol^*G\in\Seg(\PastR[+]{n})$ for every $n\geq0$, that is, when $\mol^*G\in\Seg(\PastR[+]{\omega})$.
Hence the equivalence $\mol^*$ on presheaves restricts to an equivalence on Segal presheaves.
\end{proof}

\begin{lemma}[Truncation embeddings of Segal presheaves]
\label{lem:gnerve-truncation-embedding}
Let $n\geq0$, and let $j_n\colon\Theta_n\hookrightarrow\Theta$ be the inclusion.
Pullback along $\tau_n^{\mathrm i}\colon\Theta\to\Theta_n$ satisfies the following properties:
\begin{enumerate}[label=\textup{(\roman*)}]
  \item\ilb{item:gnerve-truncation-embedding-fully-faithful}
  $(\tau_n^{\mathrm i})^*\colon\Seg(\Theta_n)\hookrightarrow\Seg(\Theta)$ is fully faithful and left adjoint to $j_n^*$.
  \item\ilb{item:gnerve-truncation-embedding-left-adjoint}
  $(\tau_n^{\mathrm i})^*$ preserves small limits and small colimits, and admits a left adjoint $L_n\colon\Seg(\Theta)\to\Seg(\Theta_n)$.
  \item\ilb{item:gnerve-truncation-embedding-nerves}
  For every $X\in\Catn{n}$, $(\tau_n^{\mathrm i})^*N_{\Theta_n}(X)\simeq N_\Theta(i_n X)$.
  \item\ilb{item:gnerve-truncation-embedding-representables}
  For every $P\in\Mol_n^+\hookrightarrow\Mol_\omega^+$ (\lk{section*.2927}{Proposition\nobreakspace 25.2.7\null \nobreakspace\textup{{\textup  {(ii)}}\null }}),
  \[
    \Lseg_{\Mol_\omega^+}\bigl(y(P)\bigr)\;\simeq\;(\tau_n^{\mathrm i})^*N_{\Theta_n}(\rho_n P)\;\simeq\;N_\Theta(i_n\rho_n P)
    \qquad\text{in }\Seg(\Theta).
  \]
  \item\ilb{item:gnerve-truncation-embedding-computad-colimits}
  The composite $N_\Theta\circ i_n\circ\Free\colon\Cpd_n\to\Seg(\Theta)$ preserves small colimits.
\end{enumerate}
\end{lemma}
\begin{proof}[prf:gnerve-truncation-embedding]
Put $t_n=\tau_n^{\mathrm i}|_\Theta$.
On Segal presheaves, \lk{lemma.4.3.5}{Lemma\nobreakspace 4.3.5\null } gives adjunctions $L_n\dashv t_n^*\dashv j_n^*$ with $t_n^*$ fully faithful.
This proves the first two clauses.
For every $X\in\Catn{n}$, evaluating the adjunction at each shape gives $t_n^*N_{\Theta_n}(X)\simeq N_\Theta(i_nX)$.
The formula for finite Segalified representables is \lk{proposition.25.2.3}{Proposition\nobreakspace 25.2.3\null }.
Finally, $N_{\Theta_n}\circ\Free$ preserves small colimits by \lk{section*.523}{Theorem\nobreakspace 5.3.28\null \nobreakspace\textup{{\textup  {(iv)}}\null }}, and its composite with the left adjoint $t_n^*$ is $N_\Theta\circ i_n\circ\Free$.
\end{proof}

\section{Active Gray products and strict cubes}
\label{sec:gnerve-active-gray-strict-cubes}

\begin{hypothesis}[Stable realization data]
\label{hyp:gray-active-stable-realization}
Write $J_a^b\colon\Mol_a^+\hookrightarrow\Mol_b^+$ for fully faithful identity extensions and $S_a\colon\Mol_a^+\hookrightarrow\Mol_\omega^+$ for the inclusions in their filtered colimit.
On active categories, $J_a^b$ is precomposition of the mark with $\walkingid^{b-a}\colon c_b\to c_a$ and $\Mol_\omega=\colim_a\Mol_a$.
The fully faithful inclusions $i_a\colon\Catn{a}\hookrightarrow\Catn{\omega}$ have $i_b\iota_{a,b}\simeq i_a$.
The realization functors satisfy
\[
 \rho_\omega S_a\simeq i_a\rho_a,\qquad
 \rho_b J_a^b\simeq\iota_{a,b}\rho_a .
\]
On active molecules, assume that $\rho_\omega(X)\in i_a(\Catn{a})$ implies $X\in S_a(\Mol_a)$, where membership denotes the essential image.
\end{hypothesis}

\begin{lemma}[Monoidal lifts with contractible realization fibres]
\label{lem:gray-monoidal-lift-subterminal}
Work in $\CatInf=\CatInf(\mathcal U_1)$ (\lk{convention.1.1.1}{Convention\nobreakspace 1.1.1\null }).
Let $E^\bullet\in\mathsf{Mon}(\CatInf)\subseteq\Fun(\Delta^{\op},\CatInf)$ be a monoidal $\infty$-category with underlying $E=E^1$, and let $\rho\colon M\to E$ be a functor.
For $g\colon M^{\times p}\to M$ let $F_g$ be the homotopy fibre of $\rho_*\colon\Map_{\CatInf}(M^{\times p},M)\to\Map_{\CatInf}(M^{\times p},E)$ over $\rho g$.
Let $\Lambda$ be the space of monoidal structures $M^\bullet$ on $M$ (with an identification $M^1\simeq M$) together with a strong monoidal functor $R\colon M^\bullet\to E^\bullet$ and an identification $R^1\simeq\rho$.
Suppose that for every point $(M^\bullet,R)$ of $\Lambda$, every $\alpha\colon[q]\to[p]$ in $\Delta$ and every $1\leq j\leq q$, the structure operation $g_{\alpha,j}=\pi_j\circ M(\alpha)\colon M^{\times p}\to M$ (Segal identifications) has $F_{g_{\alpha,j}}\simeq\ast$.
Then $\Lambda$ is $(-1)$-truncated: any two points are joined by a contractibly unique monoidal equivalence over $E^\bullet$ lifting $\id_M$.
\end{lemma}
\begin{proof}[prf:gray-monoidal-lift-subterminal]
Let $(M_0^\bullet,R_0)$ and $(M_1^\bullet,R_1)$ be points of $\Lambda$, and put
\[
  W=\fib_{R_0}\Bigl((R_1)_*\colon\Map_{\mathsf{Mon}(\CatInf)}(M_0^\bullet,M_1^\bullet)\longrightarrow\Map_{\mathsf{Mon}(\CatInf)}(M_0^\bullet,E^\bullet)\Bigr).
\]
Since $\mathsf{Mon}(\CatInf)\subseteq\Fun(\Delta^{\op},\CatInf)$ is full, the twisted-arrow end formula \cite[{Proposition~5.1}]{HGN17} expresses both mapping spaces as limits over $\TwAr(\Delta^{\op})$, and commuting homotopy fibres with limits gives
\[
  W\simeq\lim_{(\alpha^{\op}\colon[p]\to[q])\in\TwAr(\Delta^{\op})}
  \fib_{R_{0,q}\circ M_0(\alpha)}\Bigl((R_{1,q})_*\colon\Map(M_0^p,M_1^q)\longrightarrow\Map(M_0^p,E^q)\Bigr).
\]
Here $\TwAr(\mathcal I)$ projects by source and target to $\mathcal I^{\op}\times\mathcal I$, and is the opposite of the twisted-arrow category of \cite[{Proposition~5.1}]{HGN17}.
The arrow $\alpha^{\op}$ of $\Delta^{\op}$ corresponds to $\alpha\colon[q]\to[p]$ in $\Delta$.
Under the Segal equivalences $M_i^p\simeq M^{\times p}$, $M_1^q\simeq M^{\times q}$ and $E^q\simeq E^{\times q}$, the identification $R_1^1\simeq\rho$ gives $R_{1,q}\simeq\rho^{\times q}$, so the $\alpha$-term is the product over $1\leq j\leq q$ of the fibres of $\rho_*$ over $\pi_jR_{0,q}M_0(\alpha)$ (the point when $q=0$).
Since $R_0$ and $R_1$ are maps of monoids with $R_0^1\simeq\rho\simeq R_1^1$,
\[
  \pi_jR_{0,q}M_0(\alpha)\simeq\pi_jE(\alpha)R_{0,p}\simeq\pi_jE(\alpha)R_{1,p}\simeq\pi_jR_{1,q}M_1(\alpha)\simeq\rho\circ\pi_jM_1(\alpha),
\]
so the $(\alpha,j)$-factor is $F_{g_{\alpha,j}}$ for the point $(M_1^\bullet,R_1)$, which is contractible by hypothesis.
Hence $W\simeq\ast$.

Evaluation in degree one maps $W$ to $F_{\id_M}$, which is contractible ($\id_M=g_{\id_{[1]},1}$) and contains $(\id_M,\id_\rho)$; so every point of $W$ has an equivalence in degree one and is an equivalence of monoids, since degree-one evaluation detects equivalences of Segal monoids.
Thus $W$ is the path space from $(M_0^\bullet,R_0)$ to $(M_1^\bullet,R_1)$ in $(\mathsf{Mon}(\CatInf)_{/E^\bullet})^{\simeq}$, and the path space in $\Lambda$ is the fibre over $(\id_M,\id_\rho)$ of the degree-one evaluation from $W$ to $\fib_\rho(\Aut(M)\to\Map(M,E))$.
The target is a union of components of $F_{\id_M}$ containing the base point, hence contractible, and so is the fibre.
\end{proof}

\begin{proposition}[Uniqueness of the active Campion lift]
\label{prop:gray-active-campion-uniqueness}
Work in $\CatInf=\CatInf(\mathcal U_1)$ (\lk{convention.1.1.1}{Convention\nobreakspace 1.1.1\null }), and assume \lk{hypothesis.25.3.1}{Hypothesis\nobreakspace 25.3.1\null }.
Equip $\Catn{\omega}$ with Campion's product and unit the realization of the zero globe.
Suppose that for $a,b\geq0$ and atoms $A\in\Mol_a$, $B\in\Mol_b$, the product $i_a\rho_a(A)\otimes^{\mathrm{Cam}}i_b\rho_b(B)$ is equivalent to $i_{a+b}\rho_{a+b}(H)$ for an atom $H\in\Mol_{a+b}$.
Consider the space of monoidal structures on $\Mol_\omega$ with a strong monoidal functor to $(\Catn{\omega},\otimes^{\mathrm{Cam}})$ and a specified identification of the underlying functor with $\rho_\omega|_{\Mol_\omega}$.
This space is $(-1)$-truncated.
If the Campion tensor on marked molecules supplies an algebraic lift, the space is contractible with that lift as a point.
\end{proposition}
\begin{proof}[prf:gray-active-campion-uniqueness]
\emph{Step~1: realization fibres at atom-valued initial tuples.}
Let $p\geq0$ and let $g\colon\Mol_\omega^{\times p}\to\Mol_\omega$ be a functor such that, for every $m\geq0$, $\rho_\omega g(c_m,\ldots,c_m)$ (respectively $\rho_\omega g(*)$ when $p=0$) is equivalent to the stable realization of a finite-stage atom.
We show that the homotopy fibre $F_g$ of $\rho_{\omega*}\colon\Map_{\CatInf}(\Mol_\omega^{\times p},\Mol_\omega)\to\Map_{\CatInf}(\Mol_\omega^{\times p},\Catn{\omega})$ over $\rho_\omega g$ is contractible.
Filtered colimits in $\CatInf$ commute with finite products, and mapping out of a colimit exchanges it for a limit of mapping spaces.
Since homotopy fibres commute with these limits, fix $m\geq0$ and restrict to $\mathcal X=\Mol_m^{\times p}$.
Its initial object is the tuple $x_0=(c_m,\ldots,c_m)$ of identity-marked globes (\lk{definition.3.1.1}{Definition\nobreakspace 3.1.1\null }), or $*$ when $p=0$.
Let $(A,e_A)\in\Mol_d$ be an atom, with $A$ denoting its underlying category, and choose an identification $\rho_\omega g(x_0)\simeq i_d(A)$.
Stage recognition gives $g(x_0)\in S_d(\Mol_d)$.

The inclusion $S_d(\Mol_d)\subseteq\Mol_\omega$ is a cosieve.
Indeed, represent an active arrow out of an object in stage $d$ by an arrow in some $\Mol_b$ with $b\geq d$.
The source admits a map from the identity extension of $c_d$ by \lk{lemma.23.1.8}{Lemma\nobreakspace 23.1.8\null }.
Composition gives such a map to the target, so that lemma puts the target in the essential image of $J_d^b$.
Each object of $\mathcal X$ receives a map from $x_0$.
Consequently $g|_{\mathcal X}$ factors through $S_d$, and the same holds for any other functor on $\mathcal X$ with equivalent realization, by stage recognition.
Full faithfulness of $S_d$ and $i_d$ identifies the fibre on $\mathcal X$ with the fibre of $\rho_{d*}$ over the resulting functor $\varphi\colon\mathcal X\to\Catn{d}$.

The full subcategory $\Mol_d\subseteq(\Catn{d})_{c_d/}$ gives a union of components on the cores of the two functor categories.
The fibre of the larger functor category over $\varphi$ is the space of natural transformations $\const_{c_d}\to\varphi$.
Initiality of $x_0$ identifies this space with $\Map(c_d,\varphi(x_0))\simeq\Map(c_d,A)$.
The molecular fibre is a union of components in this space, and its points all give active marks at $x_0$.
It contains the lift from $g|_{\mathcal X}$.
By \lk{lemma.3.4.5}{Lemma\nobreakspace 3.4.5\null }, the active mark space of $A$ is contractible, so this nonempty union of its components is contractible.
Taking the limit over $m$ gives $F_g\simeq*$.

\emph{Step~2: comparison of two lifts.}
Let $(M^\bullet,R)$ be a point of the space, and let $g=\pi_j\circ M(\alpha)\colon\Mol_\omega^{\times p}\to\Mol_\omega$ be a structure operation.
It is an ordered iterated product of some of its arguments, or the constant functor at the unit.
On an equal-globe tuple its realization is the corresponding Campion tensor of the realized globe, by strong monoidality of $R$.
The atoms hypothesis and induction on the length identify every such tensor with the realization of a finite-stage atom; the empty product realizes the zero globe.
So $F_g\simeq\ast$ by Step~1, and the space of lifts is $(-1)$-truncated by \lk{lemma.25.3.2}{Lemma\nobreakspace 25.3.2\null }; an algebraic point, when supplied, makes it contractible.
\end{proof}

\begin{lemma}[Steiner cubes in Campion's product]
\label{lem:gray-campion-strict-cubes}
Let $I=G[1]$ be Steiner's interval complex with endpoints $0,1$ and edge $e$ with $d e=1-0$.
Use the tensor differential $d(x\otimes y)=dx\otimes y+(-1)^{\deg x}x\otimes dy$ and set $Q[n]=I^{\otimes n}$.
The strict cube $\nu Q[n]$ is a finite gaunt strict $n$-category.
In $\Catn{\omega}$ the natural image $K_n$ of the strict cube $\nu Q[n]$ is $c_1^{\otimes^{\mathrm{Cam}} n}$.
The full subcategory on the $K_n$ has discrete mapping spaces given by strict functors of cubes.
Endpoint insertions and factor collapses agree with insertion of the corresponding endpoint and application of the augmentation in $Q[n]$.
\end{lemma}
\begin{proof}[prf:gray-campion-strict-cubes]
Steiner's tensor of complexes with strongly loop-free unital bases has the tensor basis, and the strict product of their nerves is the nerve of the tensor, in the same order (\lk{proposition.A.8.1}{Proposition\nobreakspace A.8.1\null }).
In particular $Q[n]$ has the tensor basis of the interval, vanishes in degrees above $n$, and $\nu I$ is the walking arrow; for $n=0$ the empty tensor is the unit complex and its nerve is the point.
So every $Q[n]$ has a finite strongly loop-free unital basis.
On the category $\mathsf{St}$ of such complexes the nerve embedding into $\Catn{\omega}$ is fully faithful and strong monoidal, with gaunt values (\lk{proposition.4.3.13}{Proposition\nobreakspace 4.3.13\null }).

The entries of a cell of $\nu Q[n]$ vanish in degrees above $n$ (\lk{proposition.4.3.24}{Proposition\nobreakspace 4.3.24\null }), and each is a sum of distinct elements of the finite basis (\lk{proposition.A.8.5}{Proposition\nobreakspace A.8.5\null }).
Hence $\nu Q[n]$ is a finite gaunt strict $n$-category.
Strong monoidality identifies $K_n$ with $c_1^{\otimes^{\mathrm{Cam}}n}$.
Full faithfulness identifies the mapping spaces between the $K_n$ with the discrete sets of maps of complexes, which are the strict functors of the nerves (\lk{proposition.A.8.3}{Proposition\nobreakspace A.8.3\null }).
Endpoint maps and the map from the arrow to the point are strict.
Under Steiner's adjunction they are respectively the two inclusions of the unit complex into $I$ and the augmentation of $I$, and strong monoidality identifies their tensorings with the face and degeneracy maps asserted.
\end{proof}

\section{Totality of Gray cubes}
\label{sec:ctot-cubes-total}

\begin{lemma}[Loop-free directed complexes have no nonzero positive cycles]
\label{lem:gnerve-adc-positive-cycles}
Let $K$ be an augmented directed complex with a loop-free unital basis (\lk{proposition.A.8.2}{Proposition\nobreakspace A.8.2\null }), and let $r\geq0$.
If $z\in K_{r+1}^*$ satisfies $\partial z=0$, then $z=0$.
\end{lemma}
\begin{proof}[prf:gnerve-adc-positive-cycles]
Suppose for contradiction that $z=\sum_{i=1}^s n_i x_i$ with $s\geq1$, $n_i>0$, and distinct $(r+1)$-basis elements $x_i$.
For a basis element $x$ of degree $r+1$, write $x^\pm:=\partial^\pm x=\langle x\rangle_r^\pm$.
By loop-freeness there is a partial order $\leq_r$ on these elements such that $a\leq_rb$ whenever $a^+\wedge b^-\neq0$ (\lk{proposition.A.8.2}{Proposition\nobreakspace A.8.2\null }).
Choose $x_{i_0}$ minimal for $\leq_r$ among $x_1,\ldots,x_s$.

Suppose that $x_{i_0}^-=\langle x_{i_0}\rangle_r^-=0$.
If $\langle x_{i_0}\rangle_k^-=0$ with $1\leq k\leq r$, then the disjoint chains $\langle x_{i_0}\rangle_{k-1}^-$ and $\langle x_{i_0}\rangle_{k-1}^+$ differ by $\partial\langle x_{i_0}\rangle_k^-=0$, so both vanish.
Inductively $\langle x_{i_0}\rangle_0^-=0$, contrary to unitality $\epsilon\langle x_{i_0}\rangle_0^-=1$.
So some $r$-basis element $y$ occurs in $x_{i_0}^-$.
Since $\partial z=\sum_i n_i(x_i^+-x_i^-)=0$, $y$ occurs in $x_j^+$ for some $j$.
Since $x_{i_0}^+\wedge x_{i_0}^-=0$, we have $j\neq i_0$, so $x_j<_r x_{i_0}$, contradicting minimality.
\end{proof}

\begin{notation}[Iterated global homs of Gray cubes]
\label{not:ctot-cube-iterated-homs}
For every $n \geq 0$, identify $\square^n := c_1^{\otimes n} \cong \nu Q[n]$ in $\Gaunt_n \hookrightarrow \Catn{n}$ (\lk{lemma.25.3.4}{Lemma\nobreakspace 25.3.4\null }, \lk{proposition.A.8.4}{Proposition\nobreakspace A.8.4\null }), where $Q[n] = G[1]^{\otimes n}$ has strongly loop-free unital basis $B(Q[n]) = \{0,1,e\}^n$ with $de = 1 - 0$ under the Koszul orientation of \lk{convention.25.1.1}{Convention\nobreakspace 25.1.1\null }.
Write $B_j(Q[n]) \subseteq B(Q[n])$ for the basis words of degree $j$ (having $j$ occurrences of $e$).
For $n \geq 1$ and $0 \leq k \leq n - 1$, let
\[
  \hat 0_k^{(n)} := d_k^- \langle e^{\otimes n} \rangle,
  \qquad
  \hat 1_k^{(n)} := d_k^+ \langle e^{\otimes n} \rangle
\]
be the $k$-source and $k$-target of the unique top atom $\langle e^{\otimes n} \rangle$ of $\nu Q[n]$ (\lk{proposition.A.8.2}{Proposition\nobreakspace A.8.2\null }, \lk{proposition.4.3.24}{Proposition\nobreakspace 4.3.24\null }), with top $k$-chains $\langle e^{\otimes n} \rangle_k^\pm \in Q[n]_k^*$.
Recursively define the \emph{iterated global hom categories} of $\square^n$ by
\[
  H^{(0)}_n := \square^n \in \Catn{n},
  \qquad
  H^{(k+1)}_n := H^{(k)}_n\bigl(\hat 0_k^{(n)},\, \hat 1_k^{(n)}\bigr) \in \Catn{n-k-1}
  \qquad (0 \leq k \leq n-1),
\]
viewing $\hat 0_k^{(n)}$ and $\hat 1_k^{(n)}$ as objects of $H^{(k)}_n$ via the $k$-fold adjunction $\Sigma^k \dashv \Hom^{(k)}$ (\lk{lemma.4.1.2}{Lemma\nobreakspace 4.1.2\null }~\lk{section*.337}{\textup{{\textup  {(ii)}}\null }}, \lk{lemma.4.1.5}{Lemma\nobreakspace 4.1.5\null }).
For $n \geq 1$, let $p_n\colon \square^n \to \square^{n-1}$ be the last-coordinate projection $\id_{\square^{n-1}} \otimes \walkingid$, realized under $\nu$ by $\id_{Q[n-1]} \otimes \epsilon_1\colon Q[n] = Q[n-1] \otimes G[1] \to Q[n-1]$ (where $\epsilon_1(0) = \epsilon_1(1) = 1 \in G[0]_0$ and $\epsilon_1(e) = 0$).
\end{notation}

\begin{lemma}[Iterated global homs of Gray cubes are poset-directed]
\label{lem:ctot-cube-iterated-homs-directed}
Let $n \geq 1$.
\begin{enumerate}[label=\textup{(\roman*)}]
  \item\ilb{item:ctot-cube-iterated-homs-directed-poset}
  For every $0 \leq k \leq n - 1$, $H^{(k)}_n$ is a gaunt strict $(n-k)$-category directed over a finite poset $P_{n,k}$ (\lk{definition.6.6.1}{Definition\nobreakspace 6.6.1\null }), whose elements are the $k$-cells of $\nu Q[n]$ with $j$-boundaries $(\hat 0_j^{(n)}, \hat 1_j^{(n)})$ for $0 \leq j < k$ (uniquely determined by their top $k$-chain $u \in Q[n]_k^*$) and ordered by $u \leq v \iff H^{(k)}_n(u,v) \neq \varnothing$.
  Moreover, $H^{(n)}_n \simeq c_0$.
  \item\ilb{item:ctot-cube-iterated-homs-directed-base}
  For every $k \geq 0$, $H^{(k)}_{k+1} \cong c_1$ with $P_{k+1,k} = \{\hat 0_k^{(k+1)} < \hat 1_k^{(k+1)}\}$.
  \item\ilb{item:ctot-cube-iterated-homs-directed-proj}
  For every $0 \leq k \leq n - 1$, $p_n\colon \square^n \to \square^{n-1}$ sends $\hat 0_k^{(n)} \mapsto \hat 0_k^{(n-1)}$ and $\hat 1_k^{(n)} \mapsto \hat 1_k^{(n-1)}$ (when $k = n - 1$, $\hat 0_{n-1}^{(n-1)} = \hat 1_{n-1}^{(n-1)} = \langle e^{\otimes(n-1)}\rangle$), and hence restricts to a functor $p_n^{(k)}\colon H^{(k)}_n \to H^{(k)}_{n-1}$ for every $0 \leq k \leq n - 1$.
\end{enumerate}
\end{lemma}
\begin{proof}[prf:ctot-cube-iterated-homs-directed]
\emph{Assertion~\lk{section*.2939}{\textup{{\textup  {(i)}}\null }}.}
Because $\square^n \cong \nu Q[n]$ is gaunt (\lk{lemma.25.3.4}{Lemma\nobreakspace 25.3.4\null }, \lk{theorem.A.3.10}{Theorem\nobreakspace A.3.10\null }) and hom categories in $\Catn{m}$ are computed as fibres of $N_m$ (\lk{lemma.4.1.2}{Lemma\nobreakspace 4.1.2\null }~\lk{section*.337}{\textup{{\textup  {(ii)}}\null }}), which preserve $0$-truncatedness (\lk{theorem.A.3.10}{Theorem\nobreakspace A.3.10\null }), each $H^{(k)}_n$ is a gaunt strict $(n-k)$-category whose $r$-cells ($r \geq 0$) are the $(k+r)$-cells of $\nu Q[n]$ having $j$-source $\hat 0_j^{(n)}$ and $j$-target $\hat 1_j^{(n)}$ for all $0 \leq j < k$.
By \lk{proposition.4.3.24}{Proposition\nobreakspace 4.3.24\null }, an object $u \in P_{n,k}$ is uniquely determined by its top $k$-chain $u \in Q[n]_k^*$, which satisfies $\epsilon(u) = 1$ (if $k = 0$) or
\[
  du = \langle e^{\otimes n} \rangle_{k-1}^+ - \langle e^{\otimes n} \rangle_{k-1}^-
  \qquad (k \geq 1).
\]
We verify that $P_{n,k}$ is finite.
For $k = 0$, $P_{n,0} = \{0,1\}^n$ has size $2^n$.
For $k \geq 1$, write $u = \sum_{b \in B_k(Q[n])} c_b\, b$ ($c_b \in \N$).
By loop-freeness, choose a partial order $\leq_{k-1}$ on the finite basis $B_k(Q[n])$ with $a <_{k-1} b$ whenever $a^+$ and $b^-$ share a $(k-1)$-basis element (\lk{proposition.A.8.2}{Proposition\nobreakspace A.8.2\null }).
For each $b \in B_k(Q[n])$, unitality guarantees some $y \in B_{k-1}(Q[n])$ occurring in $b^-$ (with positive coefficient); since $b^+ \wedge b^- = 0$, every $a \in B_k(Q[n])$ contributing positively to the coefficient of $y$ in $du = \sum_a c_a(a^+ - a^-)$ satisfies $a <_{k-1} b$.
Hence
\[
  c_b \;\leq\; \operatorname{coeff}_y\bigl(\langle e^{\otimes n} \rangle_{k-1}^-\bigr)
  + \sum_{a <_{k-1} b} c_a\,\operatorname{coeff}_y(a^+).
\]
Induction on the finite poset $(B_k(Q[n]), \leq_{k-1})$ therefore yields a uniform finite upper bound on every $c_b$, so $P_{n,k}$ is finite.

Next, reflexivity and transitivity of $u \leq v \iff H^{(k)}_n(u,v) \neq \varnothing$ follow from identities and $k$-composition in $\nu Q[n]$.
If $H^{(k)}_n(u,v) \neq \varnothing$ and $H^{(k)}_n(v,u) \neq \varnothing$, choosing $(k+1)$-cells with top $(k+1)$-chains $a,b \in Q[n]_{k+1}^*$ gives $d(a+b) = (v-u)+(u-v) = 0$.
By \lk{lemma.25.4.1}{Lemma\nobreakspace 25.4.1\null }, $a + b = 0$, hence $a = b = 0$ by positivity in $Q[n]_{k+1}^* \cong \N^{(B_{k+1}(Q[n]))}$, so $v - u = da = 0$ and $u = v$; thus $\leq$ is a partial order.
Likewise, for any $u \in P_{n,k}$ and any $r$-cell of $H^{(k)}_n(u,u)$ (corresponding to a $(k+1+r)$-cell $x$ of $\nu Q[n]$ with $x_k^- = x_k^+ = u$), we have $dx_{k+1}^\pm = u - u = 0$, so $x_{k+1}^\pm = 0$ by \lk{lemma.25.4.1}{Lemma\nobreakspace 25.4.1\null }; inductively, $dx_j^\pm = x_{j-1}^+ - x_{j-1}^- = 0$ forces $x_j^\pm = 0$ for all $k+1 \leq j \leq k+1+r$.
Hence every cell of $H^{(k)}_n(u,u)$ is an identity on $\id_u$, so $H^{(k)}_n(u,u) \simeq c_0$.
Together with $H^{(k)}_n(u,v) = \varnothing$ for $u \not\leq v$, this places $H^{(k)}_n \in \Catn{n-k}^{\mathrm{dir}}(P_{n,k})$.

Finally, an object of $H^{(n)}_n$ is an $n$-cell of $\nu Q[n]$ with top chain $z \in Q[n]_n^* = \N \cdot e^{\otimes n}$ satisfying $dz = \langle e^{\otimes n}\rangle_{n-1}^+ - \langle e^{\otimes n}\rangle_{n-1}^- = d(e^{\otimes n})$.
Because $d(e^{\otimes n}) \neq 0$, this forces $z = e^{\otimes n}$, and since $Q[n]_j = 0$ for $j > n$, $H^{(n)}_n \simeq c_0$.

\emph{Assertion~\lk{section*.2940}{\textup{{\textup  {(ii)}}\null }}.}
The augmented directed complex $G[1]$ admits the contracting chain homotopy $s\colon G[1] \to G[1]$ defined by $s(0) = 0$, $s(1) = e$, $s(e) = 0$, satisfying $ds + sd = \id_{G[1]} - \iota_0\epsilon$.
By standard tensor product of chain homotopies, $Q[k+1] = G[1]^{\otimes(k+1)}$ is acyclic in positive degrees and has $\ker(\epsilon\colon Q[k+1]_0 \to \Z) = \im(d_1)$.
For any $u \in P_{k+1,k}$, the chain $u - \hat 0_k^{(k+1)} \in Q[k+1]_k$ satisfies $d(u - \hat 0_k^{(k+1)}) = 0$ (and $\epsilon(u - \hat 0_0^{(1)}) = 0$ for $k = 0$), so acyclicity yields $u - \hat 0_k^{(k+1)} = d(m\,e^{\otimes(k+1)}) = m(\hat 1_k^{(k+1)} - \hat 0_k^{(k+1)})$ for some $m \in \Z$, i.e.,
\[
  u = (1-m)\hat 0_k^{(k+1)} + m\hat 1_k^{(k+1)}.
\]
Since $\hat 0_k^{(k+1)}$ and $\hat 1_k^{(k+1)}$ are nonzero and disjoint ($\langle e^{\otimes(k+1)}\rangle_k^- \wedge \langle e^{\otimes(k+1)}\rangle_k^+ = 0$ by \lk{proposition.A.8.2}{Proposition\nobreakspace A.8.2\null }) while $u \in Q[k+1]_k^*$ is positive, we must have $m \in \{0,1\}$.
Thus $P_{k+1,k} = \{\hat 0_k^{(k+1)}, \hat 1_k^{(k+1)}\}$, and since $H^{(k)}_{k+1}(\hat 0_k^{(k+1)}, \hat 1_k^{(k+1)}) = H^{(k+1)}_{k+1} \simeq c_0$ by~\lk{section*.2939}{\textup{{\textup  {(i)}}\null }}, we conclude $H^{(k)}_{k+1} \cong c_1$.

\emph{Assertion~\lk{section*.2941}{\textup{{\textup  {(iii)}}\null }}.}
Applying the atom formula of \lk{proposition.A.8.1}{Proposition\nobreakspace A.8.1\null } to $e^{\otimes n} = e^{\otimes(n-1)} \otimes e$ (with $\langle e \rangle_0^- = 0$, $\langle e \rangle_0^+ = 1$, $\langle e \rangle_1^\pm = e$) gives, for every $0 \leq k \leq n - 1$ and $\alpha \in \{-,+\}$,
\begin{equation}\label{eq:ctot-cube-atom-recursion}
  \langle e^{\otimes n} \rangle_k^\alpha
  \;=\;
  \langle e^{\otimes(n-1)} \rangle_k^\alpha \otimes \langle e \rangle_0^{(-1)^k \alpha}
  \;+\;
  \langle e^{\otimes(n-1)} \rangle_{k-1}^\alpha \otimes e
\end{equation}
(omitting the second term at $k = 0$).
Applying $\id_{Q[n-1]} \otimes \epsilon_1$ kills the second term (since $\epsilon_1(e) = 0$) and sends the first term to $\langle e^{\otimes(n-1)} \rangle_k^\alpha$ (since $\epsilon_1(0) = \epsilon_1(1) = 1$).
Hence $p_n(\hat 0_k^{(n)}) = \hat 0_k^{(n-1)}$ and $p_n(\hat 1_k^{(n)}) = \hat 1_k^{(n-1)}$ for every $0 \leq k \leq n - 1$, so $p_n$ restricts inductively to $p_n^{(k)}\colon H^{(k)}_n \to H^{(k)}_{n-1}$.
\end{proof}

\begin{lemma}[Hom-cylinder induction for retractions]
\label{lem:ctot-hom-cylinder-induction}
\begin{enumerate}[label=\textup{(\roman*)}]
  \item\ilb{item:ctot-hom-cylinder-induction-proj}
  For every $Z \in \Catn{\omega}$, the natural cylinder map $\kappa_Z\colon \Sigma(Z \otimes c_1) \to \Sigma Z \otimes c_1$ of \lk{lemma.4.3.15}{Lemma\nobreakspace 4.3.15\null } satisfies
  \[
    \pr_1 \circ \kappa_Z \;\simeq\; \Sigma(\pr_1)\colon \Sigma(Z \otimes c_1) \longrightarrow \Sigma Z
  \]
  naturally in $Z \in \Catn{\omega}$, where $\pr_1 = \id \otimes \walkingid\colon (-) \otimes c_1 \to (-) \otimes c_0 \simeq \id$.
  \item\ilb{item:ctot-hom-cylinder-induction-step}
  Let $m \geq 1$, let $X,Y \in \Catn{m} \hookrightarrow \Catn{\omega}$ (\lk{proposition.4.3.6}{Proposition\nobreakspace 4.3.6\null }), let $p\colon X \to Y$ and $s\colon Y \to X$ satisfy $p \circ s \simeq \id_Y$, and let $F\colon X \otimes c_1 \to X$ be a morphism in $\Catn{\omega}$ satisfying $p \circ F \simeq p \circ \pr_1\colon X \otimes c_1 \to Y$.
  Assume that $X$ is gaunt (as are all the iterated homs $H^{(k)}_n$ to which this is applied, and all their hom categories), so that the identifications of restrictions of $F$ below are properties and agree wherever they overlap.
  \begin{enumerate}[label=\textup{(\alph*)}]
    \item\ilb{item:ctot-hom-cylinder-induction-minus}
    Suppose $F(-,1) \simeq \id_X$, $F(-,0) \simeq s \circ p$, and $a \in X$ satisfies $F(a,-) \simeq \const_a\colon c_1 \to X$.
    Then for every $u \in X$, the composite
    \[
      \Sigma\bigl(X(a,u) \otimes c_1\bigr)
      \xrightarrow{\ \kappa_{X(a,u)}\ }
      \Sigma X(a,u) \otimes c_1
      \xrightarrow{\ \varepsilon_{a,u} \otimes \id_{c_1}\ }
      X \otimes c_1
      \xrightarrow{\ F\ } X
    \]
    sends $-\mapsto a$ and $+\mapsto u$.
    Write $F_u\colon X(a,u) \otimes c_1 \to X(a,u)$ for its adjoint.
    Then $p_{a,u}\colon X(a,u) \to Y(p(a),p(u))$ admits a section $s_u\colon Y(p(a),p(u)) \to X(a,u)$ such that
    \[
      p_{a,u} \circ F_u \;\simeq\; p_{a,u} \circ \pr_1,
      \qquad
      F_u(-,0) \;\simeq\; \id_{X(a,u)},
      \qquad
      F_u(-,1) \;\simeq\; s_u \circ p_{a,u}.
    \]
    \item\ilb{item:ctot-hom-cylinder-induction-plus}
    Suppose $F(-,0) \simeq \id_X$, $F(-,1) \simeq s \circ p$, and $b \in X$ satisfies $F(b,-) \simeq \const_b\colon c_1 \to X$.
    Then for every $u \in X$, the composite
    \[
      \Sigma\bigl(X(u,b) \otimes c_1\bigr)
      \xrightarrow{\ \kappa_{X(u,b)}\ }
      \Sigma X(u,b) \otimes c_1
      \xrightarrow{\ \varepsilon_{u,b} \otimes \id_{c_1}\ }
      X \otimes c_1
      \xrightarrow{\ F\ } X
    \]
    sends $-\mapsto u$ and $+\mapsto b$.
    Write $F_u\colon X(u,b) \otimes c_1 \to X(u,b)$ for its adjoint.
    Then $p_{u,b}\colon X(u,b) \to Y(p(u),p(b))$ admits a section $s_u\colon Y(p(u),p(b)) \to X(u,b)$ such that
    \[
      p_{u,b} \circ F_u \;\simeq\; p_{u,b} \circ \pr_1,
      \qquad
      F_u(-,1) \;\simeq\; \id_{X(u,b)},
      \qquad
      F_u(-,0) \;\simeq\; s_u \circ p_{u,b}.
    \]
  \end{enumerate}
  In case~\lk{section*.2945}{\textup{{\textup  {(ii)}}\null }\nobreakspace \textup{{\textup  {(a)}}\null }} (respectively~\lk{section*.2946}{\textup{{\textup  {(ii)}}\null }\nobreakspace \textup{{\textup  {(b)}}\null }}), the functor $p_{a,u}$ (respectively $p_{u,b}$) induces an equivalence on groupoid completions:
  \[
    \abs{X(a,u)} \xrightarrow{\ \simeq\ } \abs{Y(p(a),p(u))},
    \qquad\text{resp.}\qquad
    \abs{X(u,b)} \xrightarrow{\ \simeq\ } \abs{Y(p(u),p(b))}.
  \]
\end{enumerate}
\end{lemma}
\begin{proof}[prf:ctot-hom-cylinder-induction]
\emph{Assertion~\lk{section*.2943}{\textup{{\textup  {(i)}}\null }}.}
Both $\pr_1 \circ \kappa_Z$ and $\Sigma(\pr_1)$ are natural transformations between colimit-preserving functors $\Catn{\omega} \to (\Catn{\omega})_{\partial c_1/}$ (\lk{lemma.4.3.7}{Lemma\nobreakspace 4.3.7\null }, \lk{proposition.A.8.7}{Proposition\nobreakspace A.8.7\null }).
For each $b \in \Theta$, $\Sigma b \in \Theta$ is $0$-truncated in $\Catn{\omega}$ (\lk{proposition.4.3.13}{Proposition\nobreakspace 4.3.13\null }), so $\Map_{\partial c_1/}(\Sigma Z, \Sigma b)$ is discrete for every $Z \in \Catn{\omega}$.
As in \lk{lemma.4.3.16}{Lemma\nobreakspace 4.3.16\null }, colimit generation by globes (\lk{lemma.4.3.37}{Lemma\nobreakspace 4.3.37\null }) and the reflective presentation $\PSh(\Theta) \to \Catn{\omega}$ (\lk{proposition.4.3.6}{Proposition\nobreakspace 4.3.6\null }, \cite[{Theorem~8.4.0.3, \href{https://kerodon.net/tag/03W9}{Tag\nobreakspace 03W9}}]{Lur18}, \cite[{Corollary~9.6.3.12, \href{https://kerodon.net/tag/06XT}{Tag\nobreakspace 06XT}}]{Lur18}) reduce checking the natural equivalence $\pr_1 \circ \kappa_Z \simeq \Sigma(\pr_1)$ across all $Z \in \Catn{\omega}$ to showing that $\pr_1 \circ \kappa_{c_r} = \Sigma(\pr_1)$ in the discrete set $\Map_{\partial c_1/}(\Sigma(c_r \otimes c_1), c_{r+1})$ for every $r \geq 0$.
We induct on $r \geq 0$.
On $\Sigma(c_r\otimes\{0\})$ and $\Sigma(c_r\otimes\{1\})$, the cocone equations of \lk{lemma.4.3.15}{Lemma\nobreakspace 4.3.15\null } identify $\pr_1\circ\kappa_{c_r}$ with the two whiskerings followed by collapse of the added edge.
Each collapsed whiskering is the identity on $\Sigma c_r$, since its long hom is composition with an identity.
The same endpoint restrictions hold for $\Sigma(\pr_1)$.
For $r \geq 1$, $\partial c_r = \colim_{(i,\epsilon) \in \Face_r} c_i$ with $i < r$ (\lk{notation.1.1.26}{Notation\nobreakspace 1.1.26\null }), so by naturality and the induction hypothesis, $\pr_1 \circ \kappa_{c_r}$ and $\Sigma(\pr_1)$ also agree on $\Sigma(\partial c_r \otimes c_1)$, hence on all of $\Sigma(\partial(c_r \otimes c_1))$ (for $r = 0$, $\partial(c_0 \otimes c_1) = c_0 \otimes \partial c_1$, already checked).
By \lk{lemma.4.3.19}{Lemma\nobreakspace 4.3.19\null } and pushout preservation of $\Sigma$ (\lk{lemma.4.3.7}{Lemma\nobreakspace 4.3.7\null }), $\Sigma(c_r \otimes c_1) \simeq \Sigma(\partial(c_r \otimes c_1)) \amalg_{\partial c_{r+2}} c_{r+2}$.
Since $\tau_{\leq r+1}$ inverts $\walkingid\colon c_{r+2}\to c_{r+1}$ (\lk{section*.55}{Proposition\nobreakspace 1.1.24\null \nobreakspace\textup{{\textup  {(ii)}}\null }}) and is left adjoint to the dimension inclusion (\lk{section*.54}{Proposition\nobreakspace 1.1.24\null \nobreakspace\textup{{\textup  {(i)}}\null }}), precomposition with $\walkingid$ is an equivalence $\Map(c_{r+1}, c_{r+1})\xrightarrow{\simeq}\Map(c_{r+2}, c_{r+1})$.
These mapping spaces are sets because $c_{r+1}$ is gaunt (\lk{proposition.4.3.13}{Proposition\nobreakspace 4.3.13\null }).
Both faces $c_{r+1}\to c_{r+2}$ are sections of $\walkingid$, so restriction to $\partial c_{r+2}$ is the diagonal of $\Map(c_{r+1}, c_{r+1})$ into a fibre product of sets, which is injective.
Hence two maps $\Sigma(c_r \otimes c_1) \to c_{r+1}$ agreeing on $\Sigma(\partial(c_r \otimes c_1))$ are equal, completing the induction.

\emph{Assertion~\lk{section*.2944}{\textup{{\textup  {(ii)}}\null }}.}
Since $p\circ s\simeq\id_Y$, the mapping space into $Y$ from every object is a retract of the corresponding mapping space into the gaunt category $X$.
It is therefore $0$-truncated, so the endpoint identifications in the bipointed slice are unique whenever they exist.
We prove~\lk{section*.2945}{\textup{{\textup  {(ii)}}\null }\nobreakspace \textup{{\textup  {(a)}}\null }}; the proof of~\lk{section*.2946}{\textup{{\textup  {(ii)}}\null }\nobreakspace \textup{{\textup  {(b)}}\null }} is completely symmetric (swapping $0 \leftrightarrow 1$, $a \leftrightarrow b$, and $w^- \leftrightarrow w^+$).
For $Z\in\Catn{\omega}$, let $\mathrm{ret}^-_Z\colon c_1\vee\Sigma Z\to\Sigma Z$ and $\mathrm{ret}^+_Z\colon\Sigma Z\vee c_1\to\Sigma Z$ collapse the added edge.
In the two long homs of \lk{lemma.4.3.15}{Lemma\nobreakspace 4.3.15\null }, these collapses act on $w^-_Z$ and $w^+_Z$ by composing with an identity.
Thus $\mathrm{ret}^-_Zw^-_Z\simeq\id_{\Sigma Z}$ and $\mathrm{ret}^+_Zw^+_Z\simeq\id_{\Sigma Z}$, naturally in $Z$.

Fix $u \in X$.
The composite $\Phi_u := F \circ (\varepsilon_{a,u} \otimes \id_{c_1}) \circ \kappa_{X(a,u)}$ sends $-$ to $F(a,0) = a$ (since $F(a,-) \simeq \const_a$) and $+$ to $F(u,1) = u$ (since $F(-,1) \simeq \id_X$).
Under $\Sigma \dashv \Hom_{(-)}(-,+)$ (\lk{lemma.4.3.7}{Lemma\nobreakspace 4.3.7\null }), $\Phi_u$ adjoints to $F_u\colon X(a,u) \otimes c_1 \to X(a,u)$.
\begin{itemize}
  \item \emph{Check $p_{a,u} \circ F_u \simeq p_{a,u} \circ \pr_1$.}
  Using $p \circ F \simeq p \circ \pr_1$ and~\lk{section*.2943}{\textup{{\textup  {(i)}}\null }},
  \[
    p \circ \Phi_u
    \;\simeq\; p \circ \pr_1 \circ (\varepsilon_{a,u} \otimes \id_{c_1}) \circ \kappa_{X(a,u)}
    \;\simeq\; p \circ \varepsilon_{a,u} \circ \pr_1 \circ \kappa_{X(a,u)}
    \;\simeq\; p \circ \varepsilon_{a,u} \circ \Sigma(\pr_1)
    \;\simeq\; \varepsilon_{p(a),p(u)} \circ \Sigma(p_{a,u} \circ \pr_1),
  \]
  whose adjoint is $p_{a,u} \circ F_u \simeq p_{a,u} \circ \pr_1$.

  \item \emph{Check $F_u(-,0) \simeq \id_{X(a,u)}$.}
  By \lk{lemma.4.3.15}{Lemma\nobreakspace 4.3.15\null }, the adjoint of $F_u(-,0)$ is
  \[
    F \circ (\varepsilon_{a,u} \otimes \id_{c_1}) \circ \bigl((\{-\} \otimes c_1) \vee (\Sigma X(a,u) \otimes \{1\})\bigr) \circ w^-_{X(a,u)}.
  \]
  Because $F(a,-) \simeq \const_a$ and $F(-,1) \simeq \id_X$, and these two identifications agree at $(a,1)$ since $X$ is gaunt, the outer composite factors as $\varepsilon_{a,u} \circ \mathrm{ret}^-_{X(a,u)} \circ w^-_{X(a,u)} \simeq \varepsilon_{a,u}$, whose adjoint is $\id_{X(a,u)}$.

  \item \emph{Construct $s_u$ and check $F_u(-,1) \simeq s_u \circ p_{a,u}$ and $p_{a,u} \circ s_u \simeq \id$.}
  Set $\beta_u := F(u,-)\colon c_1 \to X$, running from $F(u,0) \simeq s(p(u))$ to $F(u,1) \simeq u$.
  Since $s(p(a)) \simeq F(a,0) \simeq a$, we may define $s_u\colon Y(p(a),p(u)) \to X(a,u)$ as the adjoint of
  \[
    \Sigma Y\bigl(p(a),p(u)\bigr)
    \xrightarrow{\ w^+_{Y(p(a),p(u))}\ }
    \Sigma Y\bigl(p(a),p(u)\bigr) \vee c_1
    \xrightarrow{\ (s \circ \varepsilon_{p(a),p(u)}) \vee \beta_u\ }
    X.
  \]
  By the cocone equations of \lk{lemma.4.3.15}{Lemma\nobreakspace 4.3.15\null }, the restriction $F(-,0)\simeq s\circ p$, and naturality of $w^+$ along $p_{a,u}$, we have
  \begin{equations*}[rL]
    \varepsilon_{a,u}\circ\Sigma\bigl(F_u(-,1)\bigr)
    &\simeq \bigl((s \circ p \circ \varepsilon_{a,u}) \vee \beta_u\bigr) \circ w^+_{X(a,u)} \\
    &\simeq \bigl((s \circ \varepsilon_{p(a),p(u)}) \vee \beta_u\bigr) \circ (\Sigma p_{a,u} \vee \id_{c_1}) \circ w^+_{X(a,u)} \\
    &\simeq \bigl((s \circ \varepsilon_{p(a),p(u)}) \vee \beta_u\bigr) \circ w^+_{Y(p(a),p(u))} \circ \Sigma p_{a,u}
    \;\simeq\; \varepsilon_{a,u}\circ\Sigma(s_u\circ p_{a,u}).
  \end{equations*}
  so $F_u(-,1) \simeq s_u \circ p_{a,u}$.
  Put $D:=Y(p(a),p(u))$.
  The map $p\circ\bigl((s\circ\varepsilon_{p(a),p(u)})\vee\beta_u\bigr)$ on $\Sigma D\vee c_1$ restricts to $p\circ s\circ\varepsilon_{p(a),p(u)}\simeq\varepsilon_{p(a),p(u)}$ on $\Sigma D$ and to $p\circ\beta_u=p\circ F(u,-)\simeq\const_{p(u)}$ on $c_1$.
  Hence it is $\varepsilon_{p(a),p(u)}\circ\mathrm{ret}^+_D$, and precomposing with $w^+_D$ gives
  \[
    p\circ\varepsilon_{a,u}\circ\Sigma(s_u)
    \simeq \varepsilon_{p(a),p(u)}\circ\mathrm{ret}^+_D\circ w^+_D
    \simeq \varepsilon_{p(a),p(u)}.
  \]
  Adjunction gives $p_{a,u}\circ s_u\simeq\id_{Y(p(a),p(u))}$.
\end{itemize}

Groupoid completion is the localization to $\Catn{0}=\Spa$ by \lk{lemma.4.3.5}{Lemma\nobreakspace 4.3.5\null }, and it is strong monoidal by \lk{section*.3022}{Lemma\nobreakspace 25.6.28\null \nobreakspace\textup{{\textup  {(i)}}\null }}.
On spaces the reflected tensor is the cartesian product: both products preserve colimits separately and their comparison, induced by the projections to the two factors, is an equivalence on the pair of points.
Thus $\abs{X(a,u)\otimes c_1}\simeq\abs{X(a,u)}\times\abs{c_1}$.
Since $\abs{c_1}$ is contractible, the endpoint maps induce homotopic maps after groupoid completion.
Applying $\abs{-}$ to $F_u$ therefore yields a homotopy $\id_{\abs{X(a,u)}} \simeq \abs{F_u(-,0)} \simeq \abs{F_u(-,1)} \simeq \abs{s_u} \circ \abs{p_{a,u}}$ in $\Spa$.
Combined with $\abs{p_{a,u}} \circ \abs{s_u} \simeq \id_{\abs{Y(p(a),p(u))}}$, this proves that $\abs{p_{a,u}}\colon \abs{X(a,u)} \xrightarrow{\simeq} \abs{Y(p(a),p(u))}$ is an equivalence.
\end{proof}

\begin{proposition}[Contractibility of prefix and suffix homs of Gray cubes]
\label{prop:ctot-cube-hom-contraction}
For every $n \geq 1$, every $0 \leq k \leq n - 1$, and every $u \in P_{n,k}$ (\lk{lemma.25.4.3}{Lemma\nobreakspace 25.4.3\null }),
\[
  \abs{H^{(k)}_n\bigl(\hat 0_k^{(n)}, u\bigr)} \;\simeq\; \ast
  \qquad\text{and}\qquad
  \abs{H^{(k)}_n\bigl(u, \hat 1_k^{(n)}\bigr)} \;\simeq\; \ast.
\]
In particular, $\hat 0_k^{(n)}$ is the unique least element and $\hat 1_k^{(n)}$ is the unique greatest element of the poset $P_{n,k}$.
\end{proposition}
\begin{proof}[prf:ctot-cube-hom-contraction]
\emph{Step~1: Steiner connection morphisms on $Q[n]$.}
Define two morphisms $\mu_-, \mu_+\colon G[1] \otimes G[1] \to G[1]$ in $\mathsf{ADC}$ (\lk{notation.4.3.23}{Notation\nobreakspace 4.3.23\null }, \lk{proposition.A.8.1}{Proposition\nobreakspace A.8.1\null }) on the basis $\{0,1,e\} \times \{0,1,e\}$ by
\begin{equations*}[rL1rL]
  \mu_-(0\otimes 0) &= \mu_-(0\otimes 1) = \mu_-(1\otimes 0) = 0, & \mu_-(1\otimes 1) &= 1,\\
  \mu_-(e\otimes 0) &= \mu_-(0\otimes e) = \mu_-(e\otimes e) = 0, & \mu_-(e\otimes 1) &= \mu_-(1\otimes e) = e,
\end{equations*}
and
\begin{equations*}[rL1rL]
  \mu_+(0\otimes 0) &= 0, & \mu_+(0\otimes 1) &= \mu_+(1\otimes 0) = \mu_+(1\otimes 1) = 1,\\
  \mu_+(e\otimes 1) &= \mu_+(1\otimes e) = \mu_+(e\otimes e) = 0, & \mu_+(e\otimes 0) &= \mu_+(0\otimes e) = e.
\end{equations*}
Direct verification on all nine basis pairs under $d(x\otimes y) = dx\otimes y + (-1)^{\deg x} x\otimes dy$ (\lk{convention.25.1.1}{Convention\nobreakspace 25.1.1\null }) confirms that $\mu_-$ and $\mu_+$ are chain maps preserving positivity and augmentation: for example, $d(e\otimes e) = (1-0)\otimes e - e\otimes(1-0)$, on which $\mu_-$ evaluates to $e - 0 - e + 0 = 0 = d(0)$ and $\mu_+$ evaluates to $0 - e - 0 + e = 0 = d(0)$.
For $n \geq 1$, set
\[
  h_n^\pm \;:=\; \id_{Q[n-1]} \otimes \mu_\pm\colon Q[n] \otimes G[1] \longrightarrow Q[n]
  \qquad\text{in }\mathsf{ADC},
\]
and write $H_n^\pm := \nu(h_n^\pm)\colon \square^n \otimes c_1 \to \square^n$ under $\square^n \otimes c_1 = \square^{n+1} \cong \nu(Q[n] \otimes G[1])$ (\lk{proposition.4.3.13}{Proposition\nobreakspace 4.3.13\null }).
Writing $i_0,i_1\colon \square^{n-1} \to \square^n$ for the two last-coordinate face inclusions $\nu(\id_{Q[n-1]} \otimes \{0\})$ and $\nu(\id_{Q[n-1]} \otimes \{1\})$ (sections of $p_n$), the defining formulas of $\mu_\pm$ immediately give:
\begin{equations*}[rL1rL1rL]
  p_n \circ H_n^- &= p_n \circ \pr_1, & H_n^-(-,1) &= \id_{\square^n}, & H_n^-(-,0) &= i_0 \circ p_n, \\
  p_n \circ H_n^+ &= p_n \circ \pr_1, & H_n^+(-,0) &= \id_{\square^n}, & H_n^+(-,1) &= i_1 \circ p_n.
\end{equations*}

\emph{Step~2: boundary vanishing and iterated hom-cylinder functors.}
Fix $n \geq 1$.
We construct by induction on $0 \leq k \leq n - 1$ morphisms $F^{(k)}, G^{(k)}\colon H^{(k)}_n \otimes c_1 \to H^{(k)}_n$ in $\Catn{\omega}$ and sections $s^-_k, s^+_k\colon H^{(k)}_{n-1} \to H^{(k)}_n$ of $p_n^{(k)}$ satisfying $p_n^{(k)} \circ F^{(k)} \simeq p_n^{(k)} \circ \pr_1$ and $p_n^{(k)} \circ G^{(k)} \simeq p_n^{(k)} \circ \pr_1$, together with:
\begin{itemize}
  \item for $k$ even:
  $F^{(k)}$ is of Type~$-$ with $F^{(k)}(-,1) \simeq \id$, $F^{(k)}(-,0) \simeq s^-_k \circ p_n^{(k)}$, $F^{(k)}(\hat 0_k^{(n)},-) \simeq \const_{\hat 0_k^{(n)}}$;
  $G^{(k)}$ is of Type~$+$ with $G^{(k)}(-,0) \simeq \id$, $G^{(k)}(-,1) \simeq s^+_k \circ p_n^{(k)}$, $G^{(k)}(\hat 1_k^{(n)},-) \simeq \const_{\hat 1_k^{(n)}}$;
  \item for $k$ odd:
  $F^{(k)}$ is of Type~$+$ with $F^{(k)}(-,0) \simeq \id$, $F^{(k)}(-,1) \simeq s^-_k \circ p_n^{(k)}$, $F^{(k)}(\hat 1_k^{(n)},-) \simeq \const_{\hat 1_k^{(n)}}$;
  $G^{(k)}$ is of Type~$-$ with $G^{(k)}(-,1) \simeq \id$, $G^{(k)}(-,0) \simeq s^+_k \circ p_n^{(k)}$, $G^{(k)}(\hat 0_k^{(n)},-) \simeq \const_{\hat 0_k^{(n)}}$;
\end{itemize}
and such that the $k$-fold adjoints of $F^{(k)}$ and $G^{(k)}$ along $\varepsilon^{(k)}\colon \Sigma^k H^{(k)}_n \to \square^n$ are the composites $H_n^\pm \circ (\varepsilon^{(k)} \otimes \id_{c_1}) \circ \kappa^{(k)}_{H^{(k)}_n}$, where $\kappa^{(k)}_Z\colon \Sigma^k(Z \otimes c_1) \to (\Sigma^k Z) \otimes c_1$ is the $k$-fold iterate of $\kappa$ (\lk{lemma.4.3.15}{Lemma\nobreakspace 4.3.15\null }).
Here and below, $H_n^-$ belongs to $F^{(k)}$ and $H_n^+$ to $G^{(k)}$ for every~$k$.
In particular, by naturality of $\kappa^{(k)}$, for every $0$-cell $c\colon c_0 \to H^{(k)}_n$ (with $k$-fold adjoint $\hat c = \varepsilon^{(k)} \circ \Sigma^k(c)\colon c_k \to \square^n$), the $k$-fold adjoints of $F^{(k)}(c,-)$ and $G^{(k)}(c,-)\colon c_1 \to H^{(k)}_n$ are the composites
\begin{equation}\label{eq:ctot-iterated-kappa-adjoint}
  c_{k+1} = \Sigma^k(c_0 \otimes c_1)
  \xrightarrow{\ \kappa^{(k)}_{c_0}\ } c_k \otimes c_1
  \xrightarrow{\ \hat c \otimes \id_{c_1}\ } \square^n \otimes c_1
  \xrightarrow{\ H_n^\pm\ } \square^n.
\end{equation}

For $k = 0$, set $F^{(0)} := H_n^-$, $G^{(0)} := H_n^+$, $s^-_0 := i_0$, $s^+_0 := i_1$.
Since $\mu_-(0\otimes e) = 0$ and $\mu_+(1\otimes e) = 0$, we have $H_n^-(\hat 0_0^{(n)},-) = \const_{\hat 0_0^{(n)}}$ and $H_n^+(\hat 1_0^{(n)},-) = \const_{\hat 1_0^{(n)}}$, and the $0$-fold adjoint formula is tautological.

For the inductive step from $k$ to $k + 1$ ($0 \leq k \leq n - 2$), apply \lk{lemma.25.4.4}{Lemma\nobreakspace 25.4.4\null }~\lk{section*.2944}{\textup{{\textup  {(ii)}}\null }} to $F^{(k)}$ and $G^{(k)}$ at the pair $(\hat 0_k^{(n)}, \hat 1_k^{(n)})$ (taking $u = \hat 1_k^{(n)}$ in Type~$-$ and $u = \hat 0_k^{(n)}$ in Type~$+$).
This produces $F^{(k+1)}, G^{(k+1)}\colon H^{(k+1)}_n \otimes c_1 \to H^{(k+1)}_n$ and sections $s^-_{k+1}, s^+_{k+1}$ of $p_n^{(k+1)}$ satisfying the required endpoint and projection identities with flipped types.
Applying $\varepsilon^{(k)} \circ \Sigma^k(-)$ to the defining $1$-fold adjoint $F^{(k)} \circ (\varepsilon_{\hat 0_k^{(n)},\hat 1_k^{(n)}} \otimes \id_{c_1}) \circ \kappa_{H^{(k+1)}_n}$ and using naturality of $\kappa^{(k)}$ along $\varepsilon_{\hat 0_k^{(n)},\hat 1_k^{(n)}}$ preserves the $(k+1)$-fold adjoint formula $H_n^\pm \circ (\varepsilon^{(k+1)} \otimes \id_{c_1}) \circ \kappa^{(k+1)}_{H^{(k+1)}_n}$, and specializing to $c\colon c_0 \to H^{(k+1)}_n$ yields \lk{equation.25.2}{Equation\nobreakspace 25.2\null } at $k + 1$.

It remains to verify the endpoint-constancy conditions at $k + 1$.
For every $c \in P_{n,k+1}$ with $(k+1)$-fold adjoint $\hat c\colon c_{k+1} \to \square^n$, all four objects in \lk{equation.25.2}{Equation\nobreakspace 25.2\null } (at $k+1$) are gaunt strict $\omega$-categories with strongly loop-free atomic bases: $c_{k+2} \cong \nu G[k+2]$, $c_{k+1} \otimes c_1 \cong \nu(G[k+1] \otimes G[1])$, $\square^n \otimes c_1 \cong \nu(Q[n] \otimes G[1])$, and $\square^n \cong \nu Q[n]$ (\lk{proposition.4.3.25}{Proposition\nobreakspace 4.3.25\null }, \lk{proposition.4.3.13}{Proposition\nobreakspace 4.3.13\null }, \lk{proposition.A.8.4}{Proposition\nobreakspace A.8.4\null }).
The strict presentation and full faithfulness of \lk{proposition.4.3.13}{Proposition\nobreakspace 4.3.13\null } identify each arrow in \lk{equation.25.2}{Equation\nobreakspace 25.2\null } with the nerve of a map of strongly loop-free augmented directed complexes.
The adjoint equivalence of \lk{proposition.A.8.3}{Proposition\nobreakspace A.8.3\null } therefore computes the top chain of the composite by applying $\lambda$.
Since $(G[k+1] \otimes G[1])_{k+2} = \Z \cdot (g_{k+1} \otimes e)$ (\lk{section*.395}{Proposition\nobreakspace 4.3.25\null \nobreakspace\textup{{\textup  {(i)}}\null }}), we have $\lambda(\kappa^{(k+1)}_{c_0})(g_{k+2}) = m\,(g_{k+1} \otimes e)$ for some $m \in \N$, and hence the top $(k+2)$-chain of the $(k+2)$-cell \lk{equation.25.2}{Equation\nobreakspace 25.2\null } in $\nu Q[n]$ is
\[
  m \cdot h_n^\pm\bigl([\hat c]_{k+1} \otimes e\bigr) \;\in\; Q[n]_{k+2}^*,
\]
where $[\hat c]_{k+1} = \lambda(\hat c)(g_{k+1}) \in Q[n]_{k+1}^*$.
Now evaluate at $c = \hat 0_{k+1}^{(n)}$ and $c = \hat 1_{k+1}^{(n)}$ using \lk{equation.25.1}{Equation\nobreakspace 25.1\null }:
\begin{itemize}
  \item When $(-1)^{k+1}\alpha = -$ (i.e., $k+1$ even and $\alpha = -$, or $k+1$ odd and $\alpha = +$), every basis word in $\langle e^{\otimes n}\rangle_{k+1}^\alpha$ ends in $0$ or $e$, so $\mu_-(0\otimes e) = \mu_-(e\otimes e) = 0$ yields $h_n^-(\langle e^{\otimes n}\rangle_{k+1}^\alpha \otimes e) = 0$.
  \item When $(-1)^{k+1}\alpha = +$ (i.e., $k+1$ even and $\alpha = +$, or $k+1$ odd and $\alpha = -$), every basis word in $\langle e^{\otimes n}\rangle_{k+1}^\alpha$ ends in $1$ or $e$, so $\mu_+(1\otimes e) = \mu_+(e\otimes e) = 0$ yields $h_n^+(\langle e^{\otimes n}\rangle_{k+1}^\alpha \otimes e) = 0$.
\end{itemize}
In each case, the $(k+2)$-cell \lk{equation.25.2}{Equation\nobreakspace 25.2\null } of $\nu Q[n]$ has zero degree-$(k+2)$ chain, hence by \lk{proposition.4.3.24}{Proposition\nobreakspace 4.3.24\null } its $(k+1)$-source and $(k+1)$-target coincide and it is an identity $(k+2)$-cell.
Adjoining back across $\Sigma^{k+1} \dashv \Hom^{(k+1)}$ shows that $F^{(k+1)}(c,-)$ (respectively $G^{(k+1)}(c,-)$) is an identity $1$-cell at $c$ (which matches its value $c$ at the fixed endpoint of $c_1$), i.e., $\const_c$.
This completes the inductive construction of $F^{(k)}$ and $G^{(k)}$ for all $0 \leq k \leq n - 1$.

\emph{Step~3: contraction by induction on $n \geq k + 1$.}
Fix $k \geq 0$ and induct on $n \geq k + 1$.
For the base case $n = k + 1$, \lk{lemma.25.4.3}{Lemma\nobreakspace 25.4.3\null }~\lk{section*.2940}{\textup{{\textup  {(ii)}}\null }} gives $H^{(k)}_{k+1} \cong c_1$ with $P_{k+1,k} = \{\hat 0_k^{(k+1)} < \hat 1_k^{(k+1)}\}$, so both $H^{(k)}_{k+1}(\hat 0_k^{(k+1)}, u)$ and $H^{(k)}_{k+1}(u, \hat 1_k^{(k+1)})$ are $c_0$ (hence contractible) for every $u \in P_{k+1,k}$.

For $n \geq k + 2$ and any $u \in P_{n,k}$:
\begin{itemize}
  \item Applying \lk{lemma.25.4.4}{Lemma\nobreakspace 25.4.4\null }~\lk{section*.2945}{\textup{{\textup  {(ii)}}\null }\nobreakspace \textup{{\textup  {(a)}}\null }} to $F^{(k)}$ (when $k$ is even) or $G^{(k)}$ (when $k$ is odd) at $a = \hat 0_k^{(n)}$ yields an equivalence
  \[
    \abs{H^{(k)}_n\bigl(\hat 0_k^{(n)}, u\bigr)}
    \;\xrightarrow{\ \simeq\ }\;
    \abs{H^{(k)}_{n-1}\bigl(\hat 0_k^{(n-1)}, p_n^{(k)}(u)\bigr)}
    \;\simeq\; \ast
  \]
  by the induction hypothesis at $n - 1$.
  \item Applying \lk{lemma.25.4.4}{Lemma\nobreakspace 25.4.4\null }~\lk{section*.2946}{\textup{{\textup  {(ii)}}\null }\nobreakspace \textup{{\textup  {(b)}}\null }} to $G^{(k)}$ (when $k$ is even) or $F^{(k)}$ (when $k$ is odd) at $b = \hat 1_k^{(n)}$ yields an equivalence
  \[
    \abs{H^{(k)}_n\bigl(u, \hat 1_k^{(n)}\bigr)}
    \;\xrightarrow{\ \simeq\ }\;
    \abs{H^{(k)}_{n-1}\bigl(p_n^{(k)}(u), \hat 1_k^{(n-1)}\bigr)}
    \;\simeq\; \ast
  \]
  by the induction hypothesis at $n - 1$.
\end{itemize}
In particular, both $H^{(k)}_n(\hat 0_k^{(n)}, u)$ and $H^{(k)}_n(u, \hat 1_k^{(n)})$ have contractible (hence nonempty) groupoid completion, so $\hat 0_k^{(n)} \leq u \leq \hat 1_k^{(n)}$ for every $u \in P_{n,k}$.
\end{proof}

\begin{theorem}[All Gray cubes are total]
\label{thm:ctot-cubes-total}
For every $n \geq 0$, give the cube $\square^n=c_1^{\otimes n}$ (\lk{lemma.25.3.4}{Lemma\nobreakspace 25.3.4\null }) the mark $q_{\square^n}\colon c_n\actto\square^n$ of the $n$-fold Gray product of the marked molecule $(c_1,\id_{c_1})$, with $q_{\square^0}=\id_{c_0}$ (\lk{section*.423}{Theorem\nobreakspace 4.4.5\null \nobreakspace\textup{{\textup  {(i)}}\null }}).
For every $m \geq n$, its identity extension $J_n^m(\square^n) \in \Mol_m$ (\lk{section*.878}{Proposition\nobreakspace 8.2.36\null \nobreakspace\textup{{\textup  {(ii)}}\null }}) is a total $m$-molecule (\lk{definition.7.3.1}{Definition\nobreakspace 7.3.1\null }):
\[
  \mu_{J_n^m(\square^n)}\colon \Occ\bigl(J_n^m(\square^n)\bigr)
  \xrightarrow{\ \simeq\ }
  \Map\bigl(c_m,\, \iota_{n,m}(\square^n)\bigr).
\]
In particular ($m = n$), every Gray cube $\square^n = c_1^{\otimes n}$ ($n \geq 0$) is total.
\end{theorem}
\begin{proof}[prf:ctot-cubes-total]
For $n=0$ and every $m\geq0$, $J_0^m(\square^0)$ is the globular molecule $c_0\in\Theta_m$, which is total by \lk{section*.774}{Proposition\nobreakspace 7.3.15\null \nobreakspace\textup{{\textup  {(i)}}\null }}.
Assume now $m \geq n\geq 1$.
By \lk{corollary.7.2.4}{Corollary\nobreakspace 7.2.4\null }~\lk{section*.690}{\textup{{\textup  {(ii)}}\null }}, it suffices to show that $\Lift_m(\iota_{n,m}(\square^n); x, q_m) \simeq \ast$ for every $m$-cell $x\colon c_m \to \iota_{n,m}(\square^n)$, where $q_m := (\walkingid^{m-n})^* q_{\square^n}$ is the mark of $J_n^m(\square^n)$ (\lk{section*.878}{Proposition\nobreakspace 8.2.36\null \nobreakspace\textup{{\textup  {(ii)}}\null }}).

Under the isomorphism $\square^n \cong \nu Q[n]$ (\lk{proposition.4.3.13}{Proposition\nobreakspace 4.3.13\null }), we first identify the active mark $q_{\square^n}\colon c_n \actto \square^n$ with the top atom $\langle e^{\otimes n}\rangle$ of $\nu Q[n]$.
Throughout, we use that in the nerve $\nu K$ of a Steiner complex $K$ with a loop-free unital basis a cell is its table $(x_k^\alpha)$ of positive chains, so two $(i+1)$-cells with the same iterated endpoints $x_k^\alpha$ ($k\leq i$) and the same top chain are equal; and that if the top basis group $K_{i+1}$ is free on one basis element $b$ with $\partial b\neq0$, then an $(i+1)$-cell with the iterated endpoints of $\langle b\rangle$ has top chain $rb$ with $r\partial b=x_i^+-x_i^-=\partial b$, hence $r=1$ and the cell is $\langle b\rangle$.
For every $i \geq 0$, the top mark satisfies $t_{i+1,1} = \kappa_{c_i} \circ \Sigma(t_{i,1})$ (\lk{lemma.4.3.18}{Lemma\nobreakspace 4.3.18\null }, \lk{lemma.4.3.19}{Lemma\nobreakspace 4.3.19\null }; this is the identity recorded in the first step of \lk{section*.778}{Proof of\space Corollary\nobreakspace 7.3.16\null }).
For $i\geq0$, put $K=G[i]$ and $I=G[1]$, with vertices $0,1$ and edge $e$.
Let $\sigma K$ denote the suspended complex. It has new vertices $v_-,v_+$, with $\partial(\sigma a)=\sigma(\partial a)$ for $|a|>0$ and $\partial(\sigma a)=v_+-v_-$ for a vertex $a$ of $K$.
In the chain tables of \lk{proposition.4.3.24}{Proposition\nobreakspace 4.3.24\null }, this shifts the entries on the hom from $v_-$ to $v_+$ by one degree and hence presents the strict suspension.
Put $h_\pm=v_\pm\otimes e$.
Define an augmented directed complex map $\Phi_i\colon \sigma(K\otimes I)\to(\sigma K)\otimes I$ by sending the new endpoints to $v_-\otimes0$ and $v_+\otimes1$ and by the assignments
\[
\begin{aligned}
 \sigma(a\otimes e)&\longmapsto \sigma a\otimes e,\\
 \sigma(a\otimes0)&\longmapsto \sigma a\otimes1
                         +\begin{cases}h_- & |a|=0,\\0& |a|>0,\end{cases}\\
 \sigma(a\otimes1)&\longmapsto \sigma a\otimes0
                         +\begin{cases}h_+ & |a|=0,\\0& |a|>0.\end{cases}
\end{aligned}
\]
For $|a|>0$, interchanging $0$ and $1$ compensates for the factor $(-1)^{|a|+1}$ in the differential of $\sigma a\otimes e$ (\lk{proposition.A.8.1}{Proposition\nobreakspace A.8.1\null }).
When $|a|=1$, the coefficients of $\partial a$ sum to zero, so the added $h_\pm$ terms cancel.
For $|a|=0$, the difference $h_+-h_-=(v_+-v_-)\otimes e$ gives the first term of the differential of $\sigma a\otimes e$, and the differential of each slice image is $v_+\otimes1-v_-\otimes0$.
Thus $\Phi_i$ preserves the differential and the positive monoids.

On the suspended slices at $0$ and $1$, the map $\nu\Phi_i$ is the two crossed whiskerings of \lk{lemma.4.3.15}{Lemma\nobreakspace 4.3.15\null }: the former uses the slice at $1$ preceded by $h_-$, and the latter the slice at $0$ followed by $h_+$.
These restrictions agree with those of $\kappa_{c_i}$.
Assume the comparison holds for globe cylinders of smaller dimension.
Every basis element $a$ of $G[i]$ other than the top generator belongs to a proper globe face.
Naturality of $\kappa$ on those faces shows that $\nu\Phi_i$ and $\kappa_{c_i}$ agree on the atoms with top chain $\sigma(a\otimes e)$ for such $a$.
The two slices and these face cylinders contain every proper basis atom of $\sigma(K\otimes I)$.
For $i=0$ the slices contain all proper atoms, so the same argument starts the induction.
The proper atoms generate the lower-dimensional cells by the strict atomic-basis comparison of \lk{proposition.A.8.3}{Proposition\nobreakspace A.8.3\null }.
Consequently the two maps agree on the iterated endpoints of the top atom.
The target has one top generator $\sigma g_i\otimes e$ with nonzero boundary, since its differential has distinct terms $\sigma g_i\otimes0$ and $\sigma g_i\otimes1$ with coefficients of absolute value $1$.
The preceding chain-table argument forces the image under $\kappa_{c_i}$ of the top atom to have top chain $\sigma g_i\otimes e$, as does its image under $\nu\Phi_i$.
This proves the comparison on the top atom and closes the induction.
The formula for $t_{i+1,1}$ and the unit case $t_{0,1}=\id_{c_1}$ now give $t_{i,1}=\langle g_i\otimes e\rangle$ for every $i$.

We show by induction on $n\geq0$ that $q_{\square^n}=\langle e^{\otimes n}\rangle$.
For $n=0$ both are the unique object.
For $n\geq1$, we have $q_{\square^n} = (q_{\square^{n-1}} \otimes \id_{c_1}) \circ t_{n-1,1}$ with $t_{n-1,1}=\langle g_{n-1}\otimes e\rangle$, and $\lambda(q_{\square^{n-1}} \otimes \id_{c_1}) = \lambda(q_{\square^{n-1}}) \otimes \id_{G[1]}$ (\lk{proposition.A.8.3}{Proposition\nobreakspace A.8.3\null }, \lk{proposition.A.8.1}{Proposition\nobreakspace A.8.1\null }).
By the induction hypothesis, $\lambda(q_{\square^{n-1}})$ sends $\langle g_{n-1}\rangle_i^\alpha$ to $\langle e^{\otimes(n-1)}\rangle_i^\alpha$ for every $i\geq0$ and $\alpha\in\{-,+\}$.
The atom formula of \lk{proposition.A.8.1}{Proposition\nobreakspace A.8.1\null }, applied to $g_{n-1}\otimes e$ and to $e^{\otimes(n-1)}\otimes e$, shows that $\lambda(q_{\square^{n-1}}) \otimes \id_{G[1]}$ sends $\langle g_{n-1} \otimes e\rangle_k^\alpha$ to $\langle e^{\otimes n}\rangle_k^\alpha$ for all $0 \leq k \leq n$ and $\alpha \in \{-,+\}$.
Hence $q_{\square^n} = \langle e^{\otimes n}\rangle$.
For every $0 \leq k \leq n$, put $C^{(k)} := \iota_{n-k, m-k}(H^{(k)}_n) \in \Catn{m-k}$ (\lk{section*.54}{Proposition\nobreakspace 1.1.24\null \nobreakspace\textup{{\textup  {(i)}}\null }}), and write $q^{(k)}\colon c_{m-k} \to C^{(k)}$ for the $k$-fold hom-component of $q_m$.
Because $\iota_{r,s}$ preserves hom categories (\lk{lemma.4.1.2}{Lemma\nobreakspace 4.1.2\null }~\lk{section*.337}{\textup{{\textup  {(ii)}}\null }}, \lk{section*.54}{Proposition\nobreakspace 1.1.24\null \nobreakspace\textup{{\textup  {(i)}}\null }}) and groupoid completions ($\abs{\iota_{r,s}(D)} \simeq \abs{D}$ by \lk{section*.55}{Proposition\nobreakspace 1.1.24\null \nobreakspace\textup{{\textup  {(ii)}}\null }}), we have:
\begin{itemize}
  \item For $k = n$: $C^{(n)} = \iota_{0,m-n}(H^{(n)}_n) \simeq c_0$ (\lk{lemma.25.4.3}{Lemma\nobreakspace 25.4.3\null }~\lk{section*.2939}{\textup{{\textup  {(i)}}\null }}), so $\Lift_{m-n}(C^{(n)}; z, q^{(n)}) \simeq \ast$ for the unique $(m-n)$-cell $z$ of $c_0$ (trivially when $m = n$, and by \lk{lemma.6.3.11}{Lemma\nobreakspace 6.3.11\null } when $m > n$).
  \item For each $0 \leq k \leq n - 1$: $C^{(k)} \in \Catn{m-k}^{\mathrm{dir}}(P_{n,k})$ (\lk{lemma.25.4.3}{Lemma\nobreakspace 25.4.3\null }~\lk{section*.2939}{\textup{{\textup  {(i)}}\null }}) over the finite poset $P_{n,k}$, which has least element $\hat 0_k^{(n)}$ and greatest element $\hat 1_k^{(n)}$ (\lk{proposition.25.4.5}{Proposition\nobreakspace 25.4.5\null }), with $C^{(k)}(\hat 0_k^{(n)}, \hat 1_k^{(n)}) \simeq C^{(k+1)}$ and $q^{(k)}$ having $0$-endpoints $(\hat 0_k^{(n)}, \hat 1_k^{(n)})$ and hom-component $q^{(k+1)}$.
  Moreover, for every $u \in P_{n,k}$, \lk{proposition.25.4.5}{Proposition\nobreakspace 25.4.5\null } gives
  \[
    \abs{C^{(k)}\bigl(\hat 0_k^{(n)}, u\bigr)} \simeq \abs{H^{(k)}_n\bigl(\hat 0_k^{(n)}, u\bigr)} \simeq \ast,
    \qquad
    \abs{C^{(k)}\bigl(u, \hat 1_k^{(n)}\bigr)} \simeq \abs{H^{(k)}_n\bigl(u, \hat 1_k^{(n)}\bigr)} \simeq \ast.
  \]
\end{itemize}
Descending induction on $k = n, n-1, \ldots, 0$ via \lk{theorem.7.3.12}{Theorem\nobreakspace 7.3.12\null } therefore shows that $\Lift_{m-k}(C^{(k)}; z, q^{(k)}) \simeq \ast$ for every $(m-k)$-cell $z\colon c_{m-k} \to C^{(k)}$.
At $k = 0$, this gives $\Lift_m(\iota_{n,m}(\square^n); x, q_m) \simeq \ast$ for all $x\colon c_m \to \iota_{n,m}(\square^n)$, completing the proof.
\end{proof}

\begin{corollary}[Full faithfulness of the Gray cube category in $\Mol_\omega^+$]
\label{cor:ctot-cube-category-fully-faithful}
Let $n \geq 0$, and write $S_n(\square^n) \in \Mol_\omega^+$ for the $n$-dimensional Gray cube viewed in the stable molecular category $\Mol_\omega^+ = \colim_m \Mol_m^+$ (\lk{notation.24.5.4}{Notation\nobreakspace 24.5.4\null }, \lk{proposition.25.2.7}{Proposition\nobreakspace 25.2.7\null }).
\begin{enumerate}[label=\textup{(\roman*)}]
  \item\ilb{item:ctot-cube-category-fully-faithful-maps}
  For every $P \in \Mol_\omega^+$, stable realization $\rho_\omega\colon \Mol_\omega^+ \to \Catn{\omega}$ (\lk{proposition.25.2.3}{Proposition\nobreakspace 25.2.3\null }) induces an equivalence
  \[
    \rho_\omega\colon \Map_{\Mol_\omega^+}\bigl(P,\, S_n(\square^n)\bigr)
    \xrightarrow{\ \simeq\ }
    \Map_{\Catn{\omega}}\bigl(\rho_\omega P,\, i_n(\square^n)\bigr).
  \]
  \item\ilb{item:ctot-cube-category-fully-faithful-embed}
  Restricted to the full subcategory $\cC_\square^+ \hookrightarrow \Mol_\omega^+$ spanned by $\{S_n(\square^n)\}_{n \geq 0}$, stable realization $\rho_\omega$ is fully faithful, identifying $\cC_\square^+$ with the full subcategory of $\Catn{\omega}$ (equivalently, of $\Gaunt_\omega$) spanned by the Gray cubes $\{c_1^{\otimes n}\}_{n \geq 0}$.
\end{enumerate}
\end{corollary}
\begin{proof}[prf:ctot-cube-category-fully-faithful]
\emph{Assertion~\lk{section*.2950}{\textup{{\textup  {(i)}}\null }}.}
Choose $m \geq n$ and $P_m \in \Mol_m^+$ such that $P \simeq S_m(P_m)$ (\lk{notation.24.5.4}{Notation\nobreakspace 24.5.4\null }, \lk{proposition.25.2.7}{Proposition\nobreakspace 25.2.7\null }).
Then $S_n(\square^n) \simeq S_m(J_n^m(\square^n))$ in $\Mol_\omega^+$.
Since every transition functor $J_{r-1}^r$ is fully faithful (\lk{proposition.25.2.3}{Proposition\nobreakspace 25.2.3\null }), the colimit inclusion $S_m\colon \Mol_m^+ \hookrightarrow \Mol_\omega^+$ is fully faithful.
Likewise, $i_m\colon \Catn{m} \hookrightarrow \Catn{\omega}$ is fully faithful (\lk{proposition.4.3.6}{Proposition\nobreakspace 4.3.6\null }) and satisfies $\rho_\omega \circ S_m \simeq i_m \circ \rho_m$ (\lk{proposition.25.2.3}{Proposition\nobreakspace 25.2.3\null }) and $i_m(\iota_{n,m}(\square^n)) \simeq i_n(\square^n)$.
By \lk{theorem.25.4.6}{Theorem\nobreakspace 25.4.6\null }, $\mu_{J_n^m(\square^n)}$ is an equivalence, so the cartesian square of \lk{proposition.7.1.45}{Proposition\nobreakspace 7.1.45\null } yields
\begin{equations*}[rL]
  \Map_{\Mol_\omega^+}\bigl(S_m(P_m),\, S_m(J_n^m(\square^n))\bigr)
  &\simeq \Map_{\Mol_m^+}\bigl(P_m,\, J_n^m(\square^n)\bigr) \\
  &\xrightarrow[\ \simeq\ ]{\ \rho_m\ } \Map_{\Catn{m}}\bigl(\rho_m P_m,\, \iota_{n,m}(\square^n)\bigr)
  \;\simeq\; \Map_{\Catn{\omega}}\bigl(\rho_\omega P,\, i_n(\square^n)\bigr).
\end{equations*}

\emph{Assertion~\lk{section*.2951}{\textup{{\textup  {(ii)}}\null }}.}
Restricting~\lk{section*.2950}{\textup{{\textup  {(i)}}\null }} to $P = S_k(\square^k)$ ($k \geq 0$) shows that $\rho_\omega|_{\cC_\square^+}$ is fully faithful; its essential image consists of the gaunt strict categories $i_n(\square^n) \cong \nu Q[n]$ (\lk{lemma.25.3.4}{Lemma\nobreakspace 25.3.4\null }).
\end{proof}

\begin{definition}[The Steiner cube category and its nerve]
\label{def:gbridge-steiner-cube-category}
Use \lk{notation.4.3.23}{Notation\nobreakspace 4.3.23\null } and the strict cubes of \lk{lemma.25.3.4}{Lemma\nobreakspace 25.3.4\null }.
Let $\square_{\mathrm{St}}$ be the full subcategory of $\mathsf{ADC}$ on the complexes isomorphic to some $Q[n]=G[1]^{\otimes n}$, with the monoidal structure restricted from Steiner's tensor product, so $Q[a]\otimes Q[b]\cong Q[a+b]$ and $f\otimes g$ is the tensor product of maps.
For $K\in\square_{\mathrm{St}}$ of dimension at most $N$, the strict $\omega$-category $\nu K$ is a finite gaunt strict $N$-category (\lk{lemma.25.3.4}{Lemma\nobreakspace 25.3.4\null }); put
\[
  j(K):=N_\Theta(\nu K)\in\Seg(\Theta),
\]
regarding $\nu K\in\Gaunt_N\hookrightarrow\Catn{N}\hookrightarrow\Catn{\omega}$, so $j(Q[n])$ is the Segal nerve of the $n$th Campion cube.
For $h\colon K\to L$ in $\square_{\mathrm{St}}$, $j(h)=N_\Theta(\nu h)$.
\end{definition}

\begin{lemma}[The cube nerve is fully faithful, rigid and Campion's canonical functor]
\label{lem:gbridge-cube-embedding}
\begin{enumerate}[label=\textup{(\roman*)}]
  \item\ilb{item:gbridge-cube-embedding-ff}
    For $K,L\in\square_{\mathrm{St}}$, the map $\operatorname{Hom}_{\mathsf{ADC}}(K,L)\to\Map_{\Seg(\Theta)}(j(K),j(L))$ is an equivalence onto a discrete space.
  \item\ilb{item:gbridge-cube-embedding-rigid}
    The only automorphism of $Q[n]$ in $\mathsf{ADC}$ is the identity, and $\Aut_{\Seg(\Theta)}(j(Q[n]))\simeq\ast$ for every $n\geq0$; hence every $K\in\square_{\mathrm{St}}$ admits a unique isomorphism $u_K\colon K\xrightarrow{\cong}Q[\dim K]$, two equivalences $X\xrightarrow{\simeq}j(Q[n])$ from any object $X$ are homotopic, and the space of such equivalences is empty or contractible.
  \item\ilb{item:gbridge-cube-embedding-campion}
    Under $\Seg(\Theta)\simeq\Cat_\omega^{\mathrm{inc}}$ and the equivalence $\nu\colon\square_{\mathrm{St}}\xrightarrow{\simeq}\square$ (strong monoidal for the tensor product of complexes and the strict Gray product), $j$ is Campion's canonical functor of \lk{section*.3092}{Proposition\nobreakspace A.3.23\null \nobreakspace\textup{{\textup  {(iii)}}\null }}.
\end{enumerate}
\end{lemma}
\begin{proof}[prf:gbridge-cube-embedding]
For~\lk{section*.2953}{\textup{{\textup  {(i)}}\null }}, Steiner's adjunction identifies strict functors $\nu K\to\nu L$ with maps of augmented directed complexes $K\to L$ because the counit $\lambda\nu K\to K$ is an isomorphism for a complex with a strongly loop-free unital basis (\lk{proposition.A.8.3}{Proposition\nobreakspace A.8.3\null }).
The strict cube calculation \lk{lemma.25.3.4}{Lemma\nobreakspace 25.3.4\null } identifies those functors with the discrete mapping space $\Map_{\Seg(\Theta)}(j(K),j(L))$.

For~\lk{section*.2954}{\textup{{\textup  {(ii)}}\null }}, let $\varphi$ be an automorphism of $Q[n]$ in $\mathsf{ADC}$.
Both $\varphi$ and $\varphi^{-1}$ preserve the submonoids $Q[n]_k^*=\N B_k$, so $\varphi$ permutes each set $B_k$ of basis elements (the indecomposables of $\N B_k$) and preserves the coefficients of boundaries in the basis.
The basis is $\{0,1,e\}^n$ with $\partial(y_1\otimes\cdots\otimes y_n)=\sum_{i:\,y_i=e}(-1)^{\#\{i'<i:\,y_{i'}=e\}}\,y_1\otimes\cdots\otimes(1-0)\otimes\cdots\otimes y_n$ (\lk{lemma.25.3.4}{Lemma\nobreakspace 25.3.4\null }, \lk{proposition.A.8.1}{Proposition\nobreakspace A.8.1\null }).
A basis element of degree $k\geq1$ is determined by the set of basis elements supporting its boundary (this set records the positions of $e$ and the other values), and an edge with $\partial f=t-s$ is determined by $(s,t)$.
So $\varphi$ is an automorphism of the directed graph of edges of $\{0,1\}^n$, the Hasse diagram of the Boolean lattice, hence it is the action of a permutation $\pi$ of the coordinates on vertices; by induction on degree, using the boundary supports, $\varphi$ acts by $\pi$ on every basis element.
Suppose $\pi\neq\id$, and choose $i<j$ with $\pi(i)>\pi(j)$; let $y$ have $e$ in positions $i,j$ and $0$ elsewhere, and let $f$ have $e$ in position $j$, $1$ in position $i$ and $0$ elsewhere.
Then $f$ has coefficient $+1$ in $\partial y$, while $\varphi(f)$, with $e$ in position $\pi(j)<\pi(i)$ and $1$ in position $\pi(i)$, has coefficient $-1$ in $\partial\varphi(y)$; this contradicts $\varphi(\partial y)=\partial\varphi(y)$.
Hence $\pi=\id$ (automatically so when $n\leq1$), and $\varphi=\id$.
By~\lk{section*.2953}{\textup{{\textup  {(i)}}\null }}, $\Aut_{\Seg(\Theta)}(j(Q[n]))$ is the discrete set of $\mathsf{ADC}$-automorphisms of $Q[n]$, a point.
Two isomorphisms $K\cong Q[\dim K]$ differ by an automorphism of $Q[\dim K]$, so $u_K$ is unique.
Two equivalences $\alpha,\beta\colon X\to j(Q[n])$ differ by the automorphism $\beta\alpha^{-1}$, which is homotopic to the identity, uniquely since the automorphism space is contractible.
This argument does not use Loubaton's product.

For~\lk{section*.2955}{\textup{{\textup  {(iii)}}\null }}, $\Seg(\Theta)\simeq\lim_N\Seg(\Theta_N)$ (the site calculation in \lk{proposition.25.2.3}{Proposition\nobreakspace 25.2.3\null }), and $\Cat_\omega^{\mathrm{inc}}\simeq\lim_N\Cat_N^{\mathrm{inc}}$ along the same restrictions (\lk{section*.3090}{Proposition\nobreakspace A.3.23\null \nobreakspace\textup{{\textup  {(i)}}\null }}).
For finite $N$, $\Seg(\Theta_N)$ (\lk{definition.5.3.1}{Definition\nobreakspace 5.3.1\null }) and $\Cat_N^{\mathrm{inc}}$ are the same full subcategory of $\PSh(\Theta_N)$.
To see this, let $T=\Sigma^s([m];u_1,\ldots,u_m)$ be divided into $T_1$ and $T_2$ by a binary partition, and let
\[
  S(T):=\yo\bigl(\Sigma^s([1];u_1)\bigr)\mathop{\amalg}_{\yo(c_s)}\cdots\mathop{\amalg}_{\yo(c_s)}\yo\bigl(\Sigma^s([1];u_m)\bigr)
\]
be its spine at suspension depth~$s$ \cite[{Definition~1.7}]{Cam23b}.
The spine inclusion of $T$ factors as
\[
  S(T)=S(T_1)\mathop{\amalg}_{\yo(c_s)}S(T_2)
  \longrightarrow\yo(T_1)\mathop{\amalg}_{\yo(c_s)}\yo(T_2)
  \longrightarrow\yo(T).
\]
The first map is a composite of pushouts of the spine inclusions of $T_1$ and $T_2$, and the second is the binary-partition map.
So the binary-partition maps lie in the saturated class of the spine inclusions by two-out-of-three.
Conversely, by induction on~$m$ every spine inclusion is a composite of pushouts of binary-partition maps.
Let $\theta\in\Theta$, and let $X=\nu K$ be gaunt of dimension at most $N$.
Then $\tau_N^{\mathrm i}\theta\in\Theta_N$ (\lk{lemma.4.3.5}{Lemma\nobreakspace 4.3.5\null }) and $N_\Theta(X)(\theta)\simeq N_{\Theta_N}(X)(\tau_N^{\mathrm i}\theta)=\Map_{\Catn{N}}(\tau_N^{\mathrm i}\theta,X)$ (\lk{section*.2931}{Lemma\nobreakspace 25.2.8\null \nobreakspace\textup{{\textup  {(iii)}}\null }}, \lk{notation.5.3.5}{Notation\nobreakspace 5.3.5\null }).
This is the set $\operatorname{Hom}_{\StrCat_N}(\tau_N^{\mathrm i}\theta,X)$, because $\tau_N^{\mathrm i}\theta$ and $X$ are finite, hence compact, gaunt strict $N$-categories (\lk{proposition.A.3.18}{Proposition\nobreakspace A.3.18\null }, \lk{section*.3078}{Theorem\nobreakspace A.3.8\null \nobreakspace\textup{{\textup  {(ii)}}\null }}).
It equals $\operatorname{Hom}_{\StrCat_\omega}(\theta,X)$, because the intelligent truncation is left adjoint to the inclusion $\StrCat_N\hookrightarrow\StrCat_\omega$.
So $j(K)$ is Campion's discrete nerve of $\nu K$, naturally in $K$.
Finally, $\nu$ is fully faithful on $\square_{\mathrm{St}}$ (first paragraph), $\nu Q[n]\cong[1]^{\otimes n}$, and $\nu$ carries Steiner's tensor product to the strict Gray product (\lk{proposition.A.8.1}{Proposition\nobreakspace A.8.1\null }, \lk{section*.3091}{Proposition\nobreakspace A.3.23\null \nobreakspace\textup{{\textup  {(ii)}}\null }}).
\end{proof}

\section{Algebraic uniqueness of the Gray product}
\label{sec:gnerve-algebraic-gray-uniqueness}

\begin{lemma}[Identity extension preserves and reflects atoms]
\label{lem:gnerve-identity-extension-atoms}
Let $n\geq1$ and $X\in\Mol_{n-1}^+$.
Then $X$ lies in the essential image of $\Atom_{n-1}\hookrightarrow(\Mol_{n-1}^+)^{\Inert}$ if and only if $J_{n-1}^nX$ lies in the essential image of $\Atom_n\hookrightarrow(\Mol_n^+)^{\Inert}$ (\lk{proposition.7.2.38}{Proposition\nobreakspace 7.2.38\null }, \lk{proposition.8.2.36}{Proposition\nobreakspace 8.2.36\null }).
\end{lemma}
\begin{proof}[prf:gnerve-identity-extension-atoms]
If $X$ is an atom, then so is $J_{n-1}^nX$ by \lk{convention.7.2.37}{Convention\nobreakspace 7.2.37\null }.
Conversely, suppose that $J_{n-1}^nX$ is an atom.
Its identity is an object of the inert atomic slice over $J_{n-1}^nX$.
By \lk{section*.880}{Proposition\nobreakspace 8.2.36\null \nobreakspace\textup{{\textup  {(iv)}}\null }}, there is an inert map $A\inertto X$ from an atom $A$ whose image under $J_{n-1}^n$ is an equivalence.
Since $J_{n-1}^n$ is fully faithful (\lk{section*.877}{Proposition\nobreakspace 8.2.36\null \nobreakspace\textup{{\textup  {(i)}}\null }}), $A\inertto X$ is an equivalence.
\end{proof}

\begin{definition}[Stable atoms in $\Mol_\omega^+$]
\label{def:mpup-stable-atoms}
Regard $\Atom_n$ as a full subcategory of $(\Mol_n^+)^{\Inert}$ (\lk{proposition.7.2.38}{Proposition\nobreakspace 7.2.38\null }), and restrict the identity extensions $J_{n-1}^n$ to these subcategories (\lk{lemma.25.5.1}{Lemma\nobreakspace 25.5.1\null }).
Define the $\infty$-category of \emph{stable atoms} as the filtered colimit of full inclusions
\[
  \Atom_\omega\;:=\;\colim_{n\in\N}\Atom_n\;\hookrightarrow\;\colim_{n\in\N}(\Mol_n^+)^{\Inert}\;\simeq\;(\Mol_\omega^+)^{\Inert}.
\]
Equivalently, an object $X\in\Mol_\omega^+$ lies in $\Atom_\omega$ if and only if $X\simeq S_d(A)$ for some $d\geq0$ and $d$-atom $A\in\Mol_d$ (equivalently, $X\simeq S_n(X_n)$ with $X_n\in\Atom_n\hookrightarrow(\Mol_n^+)^{\Inert}$ for some, hence every, $n\geq\dimeff(X)$).
\end{definition}

\begin{theorem}[Stable multivariable inert lifting along $\rho_\omega$]
\label{thm:mpup-stable-multivariable-lifting}
Let $p\geq0$, and let $\phi_0^+,\phi_1^+\colon(\Mol_\omega^+)^{\times p}\to\Mol_\omega^+$ be functors preserving active and inert morphisms in each variable such that $\phi_0^+$ carries every $p$-tuple of objects of $\Atom_\omega$ into $\Atom_\omega$ (\lk{definition.25.5.2}{Definition\nobreakspace 25.5.2\null }).
Let $\bar\tau\colon\rho_\omega\phi_0^+\Rightarrow\rho_\omega\phi_1^+$ be a natural transformation in $\Fun((\Mol_\omega^+)^{\times p},\Catn{\omega})$ that is objectwise inert (meaning that for every $\mathbf X\in(\Mol_\omega^+)^{\times p}$, picking $n\geq0$ with $\phi_0^+(\mathbf X),\phi_1^+(\mathbf X)\in S_n(\Mol_n^+)$, the unique arrow in $\Catn{n}$ mapping under $i_n$ to $\bar\tau_{\mathbf X}$ is inert in $\Catn{n}$; in particular, this holds for every natural equivalence $\bar\tau$).
Then the homotopy fibre
\[
  \fib_{\bar\tau}\Bigl(
    \rho_{\omega*}\colon
    \Map_{\Fun((\Mol_\omega^+)^{\times p},\Mol_\omega^+)}(\phi_0^+,\phi_1^+)
    \longrightarrow
    \Map_{\Fun((\Mol_\omega^+)^{\times p},\Catn{\omega})}(\rho_\omega\phi_0^+,\rho_\omega\phi_1^+)
  \Bigr)
\]
is contractible.
\end{theorem}
\begin{proof}[prf:mpup-stable-multivariable-lifting]
Because $\Mol_\omega^+=\colim_{m\in\N}\Mol_m^+$ is a filtered colimit in $\CatInf$ and finite products commute with filtered colimits in $\CatInf$, we have $(\Mol_\omega^+)^{\times p}\simeq\colim_{m\in\N}(\Mol_m^+)^{\times p}$.
Hence for every $\cE\in\CatInf(\mathcal U_1)$, restriction along $S_m^{\times p}\colon(\Mol_m^+)^{\times p}\to(\Mol_\omega^+)^{\times p}$ yields $\Fun((\Mol_\omega^+)^{\times p},\cE)\simeq\lim_{m\in\N}\Fun((\Mol_m^+)^{\times p},\cE)$, and mapping spaces in this limit are limits of stage mapping spaces.
Because homotopy fibres commute with limits in $\Spa$, it suffices to show that for every fixed $m\geq0$, the stage fibre
\[
  \begin{aligned}
  \mathcal F_m
  &:=
  \fib_{\bar\tau|_{(\Mol_m^+)^{\times p}}}\Bigl(
    \rho_{\omega*}\colon\\
  &\qquad
    \Map_{\Fun((\Mol_m^+)^{\times p},\Mol_\omega^+)}(\phi_0^+ S_m^{\times p},\phi_1^+ S_m^{\times p})\\
  &\qquad
    \longrightarrow
    \Map_{\Fun((\Mol_m^+)^{\times p},\Catn{\omega})}(\rho_\omega\phi_0^+ S_m^{\times p},\rho_\omega\phi_1^+ S_m^{\times p})
  \Bigr)
  \end{aligned}
\]
is contractible.

Fix $m\geq0$.
By \lk{section*.2923}{Corollary\nobreakspace 25.2.4\null \nobreakspace\textup{{\textup  {(iii)}}\null }}, there exists a single $n\geq0$ such that both $\phi_0^+\circ S_m^{\times p}$ and $\phi_1^+\circ S_m^{\times p}$ factor through $S_n\colon\Mol_n^+\hookrightarrow\Mol_\omega^+$ via functors $\psi_0^+,\psi_1^+\colon(\Mol_m^+)^{\times p}\to\Mol_n^+$.
Because $S_n$ reflects $\Act$, $\Inert$, and atoms (\lk{proposition.8.2.36}{Proposition\nobreakspace 8.2.36\null }, \lk{lemma.25.5.1}{Lemma\nobreakspace 25.5.1\null }), $\psi_0^+$ and $\psi_1^+$ preserve $\Act$ and $\Inert$ in each variable, and $\psi_0^+$ sends every $p$-tuple of $m$-atoms into $\Atom_n\hookrightarrow(\Mol_n^+)^{\Inert}$.
Since $S_n\colon\Mol_n^+\hookrightarrow\Mol_\omega^+$ and $i_n\colon\Catn{n}\hookrightarrow\Catn{\omega}$ are fully faithful (\lk{proposition.25.2.3}{Proposition\nobreakspace 25.2.3\null }, \lk{lemma.4.3.5}{Lemma\nobreakspace 4.3.5\null }) and $\rho_\omega\circ S_n\simeq i_n\circ\rho_n$ (\lk{proposition.25.2.3}{Proposition\nobreakspace 25.2.3\null }), postcomposition with $S_n$ and $i_n$ identifies $\mathcal F_m$ with
\[
  \fib_{\bar\tau_m}\Bigl(
    \rho_{n*}\colon
    \Map_{\Fun((\Mol_m^+)^{\times p},\Mol_n^+)}(\psi_0^+,\psi_1^+)
    \longrightarrow
    \Map_{\Fun((\Mol_m^+)^{\times p},\Catn{n})}(\rho_n\psi_0^+,\rho_n\psi_1^+)
  \Bigr),
\]
where $\bar\tau_m\colon\rho_n\psi_0^+\Rightarrow\rho_n\psi_1^+$ is the unique objectwise-inert transformation lifting $\bar\tau|_{(\Mol_m^+)^{\times p}}$ along $i_n$ (well-defined independently of $n$ by \lk{section*.94}{Lemma\nobreakspace 1.2.17\null \nobreakspace\textup{{\textup  {(ii)}}\null }}).
By \lk{theorem.8.5.5}{Theorem\nobreakspace 8.5.5\null } (with $\cD=(\Mol_m^+)^{\times p}$), $\mathcal F_m\simeq\ast$.
Taking the limit over $m\geq0$ gives $\lim_m\mathcal F_m\simeq\ast$.
\end{proof}

\begin{corollary}[Realization is a monomorphism on atomic OFS-preserving multi-ary functors]
\label{cor:mpup-realization-monomorphism}
Work in $\CatInf=\CatInf(\mathcal U_1)$ (\lk{convention.1.1.1}{Convention\nobreakspace 1.1.1\null }).
Let $p\geq0$, and let $g\colon(\Mol_\omega^+)^{\times p}\to\Mol_\omega^+$ be a functor preserving active and inert morphisms in each variable and carrying $p$-tuples of objects of $\Atom_\omega$ into $\Atom_\omega$ (\lk{definition.25.5.2}{Definition\nobreakspace 25.5.2\null }).
\begin{enumerate}[label=\textup{(\roman*)}]
  \item\ilb{item:mpup-realization-monomorphism-fibre}
  The unrestricted homotopy fibre
  \[
    \mathcal L_p(g)
    \;:=\;
    \fib_{\rho_\omega\circ g}\Bigl(
      \rho_{\omega*}\colon
      \Map_{\CatInf}\bigl((\Mol_\omega^+)^{\times p},\Mol_\omega^+\bigr)
      \longrightarrow
      \Map_{\CatInf}\bigl((\Mol_\omega^+)^{\times p},\Catn{\omega}\bigr)
    \Bigr)
  \]
  is contractible, with basepoint $(g,\id_{\rho_\omega\circ g})$.
  \item\ilb{item:mpup-realization-monomorphism-aut}
  Specializing to $p=1$ and $g=\id_{\Mol_\omega^+}$, the homotopy fibre
  \[
    \mathcal A_\omega
    \;:=\;
    \fib_{\rho_\omega}\Bigl(
      \Aut_{\CatInf}(\Mol_\omega^+)
      \xrightarrow{\ \rho_{\omega*}\ }
      \Map_{\CatInf}(\Mol_\omega^+,\Catn{\omega})
    \Bigr)
  \]
  is contractible, with basepoint $(\id_{\Mol_\omega^+},\id_{\rho_\omega})$.
\end{enumerate}
\end{corollary}
\begin{proof}[prf:mpup-realization-monomorphism]
\emph{Assertion~\lk{section*.2959}{\textup{{\textup  {(i)}}\null }}.}
Let $(f,\theta)\in\mathcal L_p(g)$, so $\theta\colon\rho_\omega\circ f\xrightarrow{\simeq}\rho_\omega\circ g$ in $\Fun((\Mol_\omega^+)^{\times p},\Catn{\omega})$.
For every morphism $h$ in $(\Act)^p$ (resp.\ $(\Inert)^p$), $g(h)$ is active (resp.\ inert) in $\Mol_\omega^+$; choosing $n\geq0$ and an arrow $u_n$ of $\Mol_n^+$ with $g(h)\simeq S_n(u_n)$, we have $\rho_\omega(f(h))\simeq\rho_\omega(g(h))\simeq i_n(\rho_n(u_n))$ with $\rho_n(u_n)$ active (resp.\ inert) in $\Catn{n}$, so $f(h)$ is active (resp.\ inert) in $\Mol_\omega^+$ by \lk{section*.2921}{Corollary\nobreakspace 25.2.4\null \nobreakspace\textup{{\textup  {(i)}}\null }}.
Likewise, for every $p$-tuple $\mathbf A$ in $\Atom_\omega$, $g(\mathbf A)\in\Atom_\omega$ gives $\rho_\omega(f(\mathbf A))\simeq\rho_\omega(g(\mathbf A))\simeq i_d(A)$ for a $d$-atom $A$, so $f(\mathbf A)\in\Atom_\omega$ by \lk{section*.2922}{Corollary\nobreakspace 25.2.4\null \nobreakspace\textup{{\textup  {(ii)}}\null }}.

Because $\Map_{\Fun((\Mol_\omega^+)^{\times p},\Mol_\omega^+)}^{\simeq}(f,g)\hookrightarrow\Map_{\Fun((\Mol_\omega^+)^{\times p},\Mol_\omega^+)}(f,g)$ is a union of connected components, and every natural transformation $\sigma\colon f\Rightarrow g$ realizing the equivalence $\theta$ is objectwise an equivalence in $\Mol_\omega^+$ by \lk{section*.2921}{Corollary\nobreakspace 25.2.4\null \nobreakspace\textup{{\textup  {(i)}}\null }}, the path space from $(f,\theta)$ to $(g,\id_{\rho_\omega\circ g})$ in $\mathcal L_p(g)$ identifies with
\[
  \fib_{\theta}\Bigl(
    \rho_{\omega*}\colon
    \Map_{\Fun((\Mol_\omega^+)^{\times p},\Mol_\omega^+)}(f,g)
    \longrightarrow
    \Map_{\Fun((\Mol_\omega^+)^{\times p},\Catn{\omega})}(\rho_\omega f,\rho_\omega g)
  \Bigr),
\]
which is contractible by \lk{theorem.25.5.3}{Theorem\nobreakspace 25.5.3\null }.
Since every point of $\mathcal L_p(g)$ has contractible path space to the basepoint $(g,\id_{\rho_\omega\circ g})$, $\mathcal L_p(g)$ is contractible.

\emph{Assertion~\lk{section*.2960}{\textup{{\textup  {(ii)}}\null }}.}
Take $p=1$ and $g=\id_{\Mol_\omega^+}$.
Because $\mathcal L_1(\id_{\Mol_\omega^+})\simeq\ast$ is connected, every $(f,\theta)\in\mathcal L_1(\id_{\Mol_\omega^+})$ satisfies $f\simeq\id_{\Mol_\omega^+}$, so $f\in\Aut_{\CatInf}(\Mol_\omega^+)$.
Thus the inclusion $\mathcal A_\omega\hookrightarrow\mathcal L_1(\id_{\Mol_\omega^+})$ of unions of components is an equivalence, giving $\mathcal A_\omega\simeq\ast$.
\end{proof}

\begin{lemma}[Contractible rigidity of monoidal equivalences on $\Seg(\Mol_\omega^+)$]
\label{lem:mpup-segal-monoidal-rigidity}
Let $(\Seg(\Mol_\omega^+),\otimes_N)$ be a monoidal structure in $\mathsf{Mon}(\mathsf{Pr}^{\mathrm L})$ (i.e.\ preserving small colimits separately in each variable) such that under $\Seg(\Mol_\omega^+)\simeq\Seg(\Theta)$ (\lk{proposition.25.2.3}{Proposition\nobreakspace 25.2.3\null }) the canonical cubical functor $\Phi_\square^{\mathrm{Ste}}\colon(\square,\otimes)\to(\Seg(\Theta),\otimes_N)$, $\nu K\mapsto N_\Theta(\nu K)$ (\lk{definition.25.4.8}{Definition\nobreakspace 25.4.8\null }), admits a strong monoidal structure.
Then the homotopy fibre
\[
  \begin{aligned}
  \mathcal R(\otimes_N)
  &:=
  \fib_{\id_{\Seg(\Theta)}}\Bigl(\\
  &\qquad
    \Fun_{E_1}^{\mathrm{strong},\mathrm{cocts}}\bigl((\Seg(\Theta),\otimes^{\mathrm{Cam}}),(\Seg(\Theta),\otimes_N)\bigr)^{\simeq}\\
  &\qquad
    \longrightarrow
    \Fun^{\mathrm{cocts}}\bigl(\Seg(\Theta),\Seg(\Theta)\bigr)^{\simeq}
  \Bigr)
  \end{aligned}
\]
is contractible.
\end{lemma}
\begin{proof}[prf:mpup-segal-monoidal-rigidity]
By \lk{section*.2955}{Lemma\nobreakspace 25.4.9\null \nobreakspace\textup{{\textup  {(iii)}}\null }}, $\Phi_\square^{\mathrm{Ste}}$ is Campion's canonical functor $\square\to\Seg(\Theta)$ (\lk{section*.3092}{Proposition\nobreakspace A.3.23\null \nobreakspace\textup{{\textup  {(iii)}}\null }}).
Denote it by~$j$.
On $\Seg(\Theta)$, $\otimes^{\mathrm{Cam}}$ is by construction the descended Day convolution of Steiner's product, in the same factor order (\lk{section*.3093}{Proposition\nobreakspace A.3.23\null \nobreakspace\textup{{\textup  {(iv)}}\null }}), so $j$ is strong monoidal into $\otimes^{\mathrm{Cam}}$.
Since $\otimes_N$ preserves small colimits in each variable and $\Seg(\Theta)$ is presentable, $\otimes_N$ is biclosed by the adjoint functor theorem \cite[{Theorem~9.5.2.1, \href{https://kerodon.net/tag/06Q5}{Tag\nobreakspace 06Q5}}]{Lur18}.
Consider the square of spaces induced by restriction along $j$:
\[
  \dg{205}{401.84793pt}{30.08986pt}{31.07474pt}
\]
By Campion's Theorem~C (\lk{section*.3112}{Proposition\nobreakspace A.8.8\null \nobreakspace\textup{{\textup  {(iii)}}\null }}, with $L_S=\id$ and $\mathcal E=(\Seg(\Theta),\otimes_N)$), the top map is a monomorphism whose image consists of the strong monoidal functors whose underlying functor extends cocontinuously.
By density of the Gray cubes (\lk{section*.3110}{Proposition\nobreakspace A.8.8\null \nobreakspace\textup{{\textup  {(i)}}\null }}, which rests on \cite{Cam22}), the restricted Yoneda functor $\Seg(\Theta)\to\PSh(\square)$ is fully faithful, so $\Seg(\Theta)$ is a reflective localization of $\PSh(\square)$ and the bottom map is a monomorphism onto the functors that extend cocontinuously.
Hence the square is cartesian, and $\mathcal R(\otimes_N)$ is the fibre over $j$ of the right-hand map: the space of strong monoidal structures on the functor $j\colon(\square,\otimes)\to(\Seg(\Theta),\otimes_N)$.
It is nonempty by hypothesis.

Let $\mathcal C\subseteq\Seg(\Theta)$ be the replete full subcategory on the objects $j(\square^n)$, $n\geq0$.
A strong monoidal structure on $j$ shows that $\mathcal C$ contains the unit of $\otimes_N$ and is closed under $\otimes_N$, so $\mathcal C$ is a full monoidal subcategory (\lk{proposition.A.7.6}{Proposition\nobreakspace A.7.6\null }); its mapping spaces are discrete (\lk{lemma.25.3.4}{Lemma\nobreakspace 25.3.4\null } and full faithfulness of the univalent inclusion), so it is a monoidal $1$-category, and a strong monoidal structure on $j\colon\square\to\mathcal C$ is classical data: isomorphisms $\psi_{K,L}\colon j(K)\otimes_Nj(L)\to j(K\otimes L)$ and a unit isomorphism, natural and satisfying the associativity and unit axioms (as in Step~1 of \lk{section*.3013}{Proof of\space Proposition\nobreakspace 25.6.22\null }).
Since these are properties of such data, $\mathcal R(\otimes_N)$ is a set.
If $\psi,\psi'$ are two such structures, then $\psi_{K,L}$ and $\psi'_{K,L}$ are equivalences from the same object onto $j(K\otimes L)\cong j(\square^{\dim K+\dim L})$, hence equal by \lk{section*.2954}{Lemma\nobreakspace 25.4.9\null \nobreakspace\textup{{\textup  {(ii)}}\null }}; likewise the unit isomorphisms, which are equivalences onto $j(\square^0)$.
Hence $\mathcal R(\otimes_N)\simeq\ast$.
\end{proof}

\subsection{Purely algebraic uniqueness on $\Mol_\omega^+$ via cube totality}
\label{subsec:gray-algebraic-uniqueness}

\begin{notation}[Spaces of candidate Campion structures]
\label{not:gray-campion-structure-spaces}
Use the stable realization of \lk{proposition.25.2.3}{Proposition\nobreakspace 25.2.3\null }.
Under the restriction equivalence $\Seg(\Mol_\omega^+)\simeq\Seg(\Theta)$, the identification $\Lseg \yo S_n\simeq N_\Theta i_n\rho_n$ is natural on $\Mol_n^+$ and compatible with stage inclusions.
Along a transition both comparisons evaluate every Segal presheaf at the same stable object.
Realization identifies the full subcategory of $\Mol_\omega^+$ on the Gray cubes $S_n(\square^n)$ with the cube category $\square$ (\lk{section*.2951}{Corollary\nobreakspace 25.4.7\null \nobreakspace\textup{{\textup  {(ii)}}\null }}, \lk{lemma.25.3.4}{Lemma\nobreakspace 25.3.4\null }).
Denote by $j_\square^+\colon\square\to\Mol_\omega^+$ the inverse of this identification followed by the inclusion.

Let $\mathcal M(\Mol_\omega^+)$ be the homotopy fibre at $\Mol_\omega^+$ of evaluation in degree one on the space of monoid objects of $\CatInf$.
A point of $\mathcal M(\Mol_\omega^+)$ has \emph{Day--Segal descent} if Day convolution with every presheaf on $\Mol_\omega^+$, on either side, preserves $\Lseg_{\Mol_\omega^+}$-equivalences.
\begin{enumerate}[label=\textup{(\arabic*)}]
  \item\ilb{item:gray-campion-structure-spaces-realized}
  Let $\mathcal M_{\mathrm{Gray}}(\Mol_\omega^+)$ be the space of points of $\mathcal M(\Mol_\omega^+)$ equipped with a strong monoidal functor to Campion's product on $\Catn{\omega}$ and an identification of its degree-one functor with the fixed realization $\rho_\omega$.
  \item\ilb{item:gray-campion-structure-spaces-intrinsic}
  Let $\mathcal M_{\mathrm{Gray}}^{\mathrm{intr}}(\Mol_\omega^+)\subseteq\mathcal M(\Mol_\omega^+)$ be the union of the components with Day--Segal descent for which $j_\square^+$ admits a strong monoidal structure.
  \item\ilb{item:gray-campion-structure-spaces-segal}
  Let $\mathcal M_{\mathrm{Gray}}^{\mathrm{Seg}}(\Mol_\omega^+)\subseteq\mathcal M(\Mol_\omega^+)$ be the union of the components with Day--Segal descent for which the canonical cubical functor into $\Seg(\Theta)$ admits a strong monoidal structure for the descended tensor.
\end{enumerate}
For each \(n\geq0\), write \(\Luniv_n\colon\Seg(\Theta_n)\to\Catn{n}\) for the finite-stage univalent reflector.
\end{notation}

\begin{theorem}[Purely algebraic uniqueness of the Gray monoidal structure on $\Mol_\omega^+$]
\label{thm:gray-algebraic-uniqueness}
Use the spaces of \lk{notation.25.5.6}{Notation\nobreakspace 25.5.6\null }. Work on $\Mol_\omega^+=\colim_n\Mol_n^+$ with the realization $\rho_\omega=\Luniv\circ\Lseg_{\Mol_\omega^+}\circ \yo\colon\Mol_\omega^+\to\Catn{\omega}$ and the Campion product of \lk{proposition.A.8.7}{Proposition\nobreakspace A.8.7\null }.
Then:
\begin{enumerate}[label=\textup{(\roman*)}]
  \item\ilb{item:gray-algebraic-uniqueness-automatic}
    Every point $(M_\bullet,e,R_\bullet)\in\mathcal M_{\mathrm{Gray}}(\Mol_\omega^+)$ automatically has unit $1_M\simeq c_0$, preserves $\Act$, $\Inert$, and $\Atom_\omega$ in every $p$-ary operation $\pi_j\circ M(\alpha)$, satisfies $\dimeff(P\otimes Q)=\dimeff(P)+\dimeff(Q)$ for all $P,Q\in\Mol_\omega^+$, and restricts on $\Mol_\omega=(\Mol_\omega^+)^{\Act}$ to $(\Mol_\omega,\otimes^{\mathrm{alg}},c_0)$ (\lk{lemma.4.3.34}{Lemma\nobreakspace 4.3.34\null }) uniquely up to contractible choice over $(\Catn{\omega},\otimes^{\mathrm{Cam}},c_0)$.
  \item\ilb{item:gray-algebraic-uniqueness-subterminal}
    Both $\mathcal M_{\mathrm{Gray}}(\Mol_\omega^+)$ and $\mathcal M_{\mathrm{Gray}}^{\mathrm{intr}}(\Mol_\omega^+)$ are $(-1)$-truncated (empty or contractible): any two points are connected by a contractibly unique monoidal equivalence lifting $\id_{\Mol_\omega^+}$.
  \item\ilb{item:gray-algebraic-uniqueness-day}
    For every point $(M_\bullet,e)\in\mathcal M_{\mathrm{Gray}}^{\mathrm{intr}}(\Mol_\omega^+)$, Day convolution on $\PSh(\Mol_\omega^+)$ followed by $\Lseg_{\Mol_\omega^+}$ induces on $\fCatn{\omega}\simeq\Seg(\Mol_\omega^+)\simeq\Seg(\Theta)$ (\lk{proposition.25.2.3}{Proposition\nobreakspace 25.2.3\null }) Campion's Gray product $(\Seg(\Theta),\otimes^{\mathrm{Cam}},c_0)$ uniquely up to contractible choice lifting $\id_{\Seg(\Theta)}$, and further localization along $\Luniv$ (resp.\ $\Luniv_n\circ L_n$) induces Campion's Gray product on $\Catn{\omega}$ (resp.\ $\Catn{n}$); moreover, $(M_\bullet,e)$ lifts uniquely to a point of $\mathcal M_{\mathrm{Gray}}(\Mol_\omega^+)$ and hence enjoys all automatic properties of~\lk{section*.2966}{\textup{{\textup  {(i)}}\null }}.
\end{enumerate}
\end{theorem}
\begin{proof}[prf:gray-algebraic-uniqueness]
\emph{Assertion~\lk{section*.2966}{\textup{{\textup  {(i)}}\null }}.}
Let $(M_\bullet,e,R_\bullet)\in\mathcal M_{\mathrm{Gray}}(\Mol_\omega^+)$, with product $\otimes$ and unit $1_M$.
Strong monoidality of $R_\bullet$ gives $\rho_\omega(1_M)\simeq i_0(\ast)$.
By \lk{proposition.25.2.3}{Proposition\nobreakspace 25.2.3\null }, $1_M$ lies in the essential image of $S_0$, so $1_M\simeq c_0$ (\lk{convention.7.1.47}{Convention\nobreakspace 7.1.47\null }).
Given an active (resp.\ inert) morphism $f\colon X\to Y$ in $\Mol_\omega^+$ and $Z\in\Mol_\omega^+$, choose $a,b\geq0$ so that $f\simeq S_a(f_a)$ and $Z\simeq S_b(Z_b)$.
Then $\rho_\omega(f)\simeq i_a(\rho_a f_a)$ with $\rho_a f_a$ active (resp.\ inert) in $\Catn{a}$ (\lk{proposition.25.2.3}{Proposition\nobreakspace 25.2.3\null }, \lk{section*.2921}{Corollary\nobreakspace 25.2.4\null \nobreakspace\textup{{\textup  {(i)}}\null }}), and $\rho_\omega(Z)\simeq i_b(\rho_b Z_b)$.
By strong monoidality of $R_\bullet$ and \lk{lemma.4.3.34}{Lemma\nobreakspace 4.3.34\null },
\[
  \rho_\omega(f\otimes\id_Z)
  \;\simeq\;
  i_a(\rho_a f_a)\otimes^{\mathrm{Cam}}i_b(\rho_b Z_b)
  \;\simeq\;
  i_{a+b}\bigl(\rho_a f_a\otimes^{\mathrm{Cam}}\rho_b Z_b\bigr),
\]
where $\rho_a f_a\otimes^{\mathrm{Cam}}\rho_b Z_b$ is active (resp.\ inert) in $\Catn{a+b}$; hence $f\otimes\id_Z$ is active (resp.\ inert) in $\Mol_\omega^+$ by \lk{section*.2921}{Corollary\nobreakspace 25.2.4\null \nobreakspace\textup{{\textup  {(i)}}\null }} (and symmetrically for $\id_Z\otimes f$).
Likewise, for $A=S_a(A_a),B=S_b(B_b)\in\Atom_\omega$ ($A_a$ an $a$-atom, $B_b$ a $b$-atom), $\rho_\omega(A\otimes B)\simeq i_{a+b}(\rho_a A_a\otimes^{\mathrm{Cam}}\rho_b B_b)$ is $i_{a+b}$ of an $(a+b)$-atom by \lk{lemma.4.3.34}{Lemma\nobreakspace 4.3.34\null }, so $A\otimes B\in\Atom_\omega$ by \lk{section*.2922}{Corollary\nobreakspace 25.2.4\null \nobreakspace\textup{{\textup  {(ii)}}\null }}.
Every $p$-ary operation $\pi_j\circ M(\alpha)$ is either $\const_{1_M}\simeq\const_{c_0}$ or an iterated tensor product, hence preserves $\Act$, $\Inert$, and $\Atom_\omega$.
Let $P,Q\in\Mol_\omega^+$, $a=\dimeff(P)$, and $b=\dimeff(Q)$.
By \lk{proposition.25.2.3}{Proposition\nobreakspace 25.2.3\null }, choose $P_a\in\Mol_a^+$ and $Q_b\in\Mol_b^+$ with $S_aP_a\simeq P$ and $S_bQ_b\simeq Q$.
Strong monoidality identifies $\rho_\omega(P\otimes Q)\simeq i_{a+b}(\rho_a P_a\otimes^{\mathrm{Cam}}\rho_bQ_b)$.
By \lk{lemma.4.3.34}{Lemma\nobreakspace 4.3.34\null }, this finite product has no generators above degree $a+b$, and its space of degree-$a+b$ generators is
\[
  \Gen_a(\rho_aP_a)\times\Gen_b(\rho_bQ_b)\neq\varnothing.
\]
Thus $\dimeff(P\otimes Q)=a+b$ by \lk{proposition.25.2.3}{Proposition\nobreakspace 25.2.3\null } and \lk{lemma.23.1.8}{Lemma\nobreakspace 23.1.8\null }.
Finally, under \lk{hypothesis.25.3.1}{Hypothesis\nobreakspace 25.3.1\null }, restricting $(M_\bullet,R_\bullet)$ to $\Mol_\omega=(\Mol_\omega^+)^{\Act}$ gives a point of the contractible active lift space of \lk{lemma.4.3.34}{Lemma\nobreakspace 4.3.34\null } and \lk{proposition.25.3.3}{Proposition\nobreakspace 25.3.3\null }.

\emph{Assertions~\lk{section*.2967}{\textup{{\textup  {(ii)}}\null }} and~\lk{section*.2968}{\textup{{\textup  {(iii)}}\null }}.}
Let $(M_\bullet,e,R_\bullet)\in\mathcal M_{\mathrm{Gray}}(\Mol_\omega^+)$ and let $g=\pi_j\circ M(\alpha)\colon(\Mol_\omega^+)^{\times p}\to\Mol_\omega^+$ be a structure operation.
By~\lk{section*.2966}{\textup{{\textup  {(i)}}\null }} for this point, $g$ preserves $\Act$ and $\Inert$ in each variable and carries $(\Atom_\omega)^{\times p}$ into $\Atom_\omega$, so its realization fibre $\mathcal L_p(g)$ is contractible by \lk{section*.2959}{Corollary\nobreakspace 25.5.4\null \nobreakspace\textup{{\textup  {(i)}}\null }}.
Hence $\mathcal M_{\mathrm{Gray}}(\Mol_\omega^+)$ is $(-1)$-truncated by \lk{lemma.25.3.2}{Lemma\nobreakspace 25.3.2\null }, applied to $\rho_\omega\colon\Mol_\omega^+\to\Catn{\omega}$ and $E^\bullet=(\Catn{\omega},\otimes^{\mathrm{Cam}})^\bullet$.

Now consider the intrinsic space of \lk{notation.25.5.6}{Notation\nobreakspace 25.5.6\null }. At an intrinsic point the strong monoidal $j_\square^+$, followed by the strong monoidal composite $\Lseg \yo$ for the descended Day product, gives the required Segal-level cube functor: the stated finite representable comparison identifies it with the strict cube nerve on all cube maps. Thus the intrinsic space is contained in the Segal-level space.
For a product in $\mathcal M_{\mathrm{Gray}}^{\mathrm{Seg}}$, let $\mathcal B$ record a descended product on $\Seg(\Mol_\omega^+)$ and a strong monoidal lift of the fixed Segal reflector.
We claim that the forgetful map $p_1\colon\mathcal B\to\mathcal M_{\mathrm{Gray}}^{\mathrm{Seg}}$ is an equivalence.
Fix a point of $\mathcal M_{\mathrm{Gray}}^{\mathrm{Seg}}$ with its Day convolution on $\PSh(\Mol_\omega^+)$ (\lk{proposition.A.7.4}{Proposition\nobreakspace A.7.4\null }), and let $W$ be the class of $\Lseg_{\Mol_\omega^+}$-equivalences, which is closed under tensoring on both sides by Day--Segal descent.
A descended product with a strong monoidal lift of $\Lseg_{\Mol_\omega^+}$ exists by \lk{proposition.A.7.5}{Proposition\nobreakspace A.7.5\null }.
By \lk{proposition.A.7.7}{Proposition\nobreakspace A.7.7\null }, applied in $\mathcal U_1$, every such lift factors uniquely through the universal monoidal localization at $W$.
The comparison functor is an equivalence, since both underlying functors localize at $W$.
Hence the space of strong monoidal functors with variable target that localize $\PSh(\Mol_\omega^+)$ at $W$ is contractible, and so is the space of underlying localizations.
The fibre of $p_1$ is the fibre of the forgetful map between these two spaces at the fixed reflector $\Lseg_{\Mol_\omega^+}$, so it is contractible.
Let $p_2\colon\mathcal B'\to\mathcal B$ also record a strong monoidal equivalence from the Campion product to the descended product over the identity of $\Seg(\Theta)$.
Its fibres are contractible by \lk{lemma.25.5.5}{Lemma\nobreakspace 25.5.5\null }.
Composing the Day Yoneda embedding, the Segal reflector, the inverse of this equivalence, and the strong monoidal reflector $\Luniv$ of \lk{section*.3022}{Lemma\nobreakspace 25.6.28\null \nobreakspace\textup{{\textup  {(i)}}\null }} gives a map $\Psi\colon\mathcal B'\to\mathcal M_{\mathrm{Gray}}$ over the space of products.
Indeed, its underlying functor is $\rho_\omega=\Luniv\Lseg \yo$.
Thus the composite of $\Psi\circ(p_1\circ p_2)^{-1}$ with the forgetful map $\mathrm{fgt}$ is the inclusion $\mathcal M_{\mathrm{Gray}}^{\mathrm{Seg}}\hookrightarrow\mathcal M(\Mol_\omega^+)$.

Pull $\mathrm{fgt}$ back along the union of components $\mathcal M_{\mathrm{Gray}}^{\mathrm{Seg}}(\Mol_\omega^+)\hookrightarrow\mathcal M(\Mol_\omega^+)$ and call the pullback $A_{\mathrm{Seg}}$. Its projection to $\mathcal M_{\mathrm{Gray}}(\Mol_\omega^+)$ is again a union of components, so $A_{\mathrm{Seg}}$ is $(-1)$-truncated. The displayed homotopy gives a section of $A_{\mathrm{Seg}}\to\mathcal M_{\mathrm{Gray}}^{\mathrm{Seg}}(\Mol_\omega^+)$, exhibiting the Segal space as a retract of $A_{\mathrm{Seg}}$. Thus both the Segal space and its intrinsic union of components are $(-1)$-truncated. Whenever the underlying product belongs to the intrinsic space, the fibre of its lift to the realization space is nonempty and $(-1)$-truncated, hence contractible.
Furthermore, for any point $(M_\bullet,e)\in\mathcal M_{\mathrm{Gray}}^{\mathrm{intr}}(\Mol_\omega^+)$, the contractible fibres of $p_1$ and $p_2$ exhibit $(\Seg(\Mol_\omega^+),\otimes_{\mathrm{Seg}})\simeq(\Seg(\Theta),\otimes^{\mathrm{Cam}},c_0)$ uniquely up to contractible choice over $\id_{\Seg(\Theta)}$, whence $\Luniv$ and $\Luniv_n\circ L_n$ induce Campion's Gray products on $\Catn{\omega}$ and $\Catn{n}$ by \lk{section*.3022}{Lemma\nobreakspace 25.6.28\null \nobreakspace\textup{{\textup  {(i)}}\null }}, and $\Psi\circ(p_1\circ p_2)^{-1}$ provides the unique lift to $\mathcal M_{\mathrm{Gray}}(\Mol_\omega^+)$, giving~\lk{section*.2966}{\textup{{\textup  {(i)}}\null }}.
\end{proof}

\section{Seifert--van Kampen descent and geometric Gray cubes}\label{sec:gnerve-cubes}

Day convolution of $\otimes^{\mathrm{geo}}$ on $\PastR[+]{\omega}\simeq\Mol_\omega^+$ descends along the Segal localization to a monoidal structure $(\Seg(\Theta),\otimes^{\mathrm{geo}},c_0)$ preserving small colimits separately in each variable (\lk{theorem.25.6.4}{Theorem\nobreakspace 25.6.4\null }).
After this localization the geometric Gray cubes $Q^{\mathrm{geo}}_n(A)$ become the nerves $j(Q[n])$ of the Steiner cubes (\lk{lemma.25.6.20}{Lemma\nobreakspace 25.6.20\null }).
The full cube functor $j$ is strong monoidal for $\otimes^{\mathrm{geo}}$ (\lk{proposition.25.6.22}{Proposition\nobreakspace 25.6.22\null }).

\begin{construction}[Commuting cut collapses]
\label{con:gnerve-cut-translations}
Let $a\geq1$, let $r\in\{1,\ldots,a\}$, and let $Y\in\Past(\FlagR{a})$ have a strong transverse cut $(0,\varepsilon)$ in direction $x_r$ (\lk{definition.19.8.1}{Definition\nobreakspace 19.8.1\null }).
Define $\ell\colon[0,1]\to[0,\infty]$ by
\[
  \ell(0):=\infty,
  \qquad
  \ell(s):=3\cdot 2^j-1-2^{2j+1}s
  \qquad\bigl(s\in[2^{-j-1},2^{-j}],\ j\geq0\bigr).
\]
For $s,t\in[0,1]$, define the \emph{cut collapses} $\psi_{-,s},\psi_{+,t}\colon\R^a\to\R^a$ by fixing $x_j$ for all $j\neq r$ and acting on the $r$th coordinate by
\[
  \psi_{-,s}(x)_r:=x_r-\clamp_{[0,\ell(s)]}\Bigl(x_r-\frac{3\varepsilon}{4}\Bigr),
  \qquad
  \psi_{+,t}(x)_r:=-\psi_{-,t}(-x)_r,
\]
where $\clamp_{[0,\infty]}(v):=\max\{0,v\}$.
For $x\in\R^a$ and $T=(T_1,T_2)\in\DSt{2}$, where $1\geq T_1\geq T_2\geq0$ are the cumulative heights (\lk{lemma.13.4.2}{Lemma\nobreakspace 13.4.2\null }), put
\[
  H_+(x,T):=(\psi_{-,T_1}\circ\psi_{+,T_2})(x),
  \qquad
  H_-(x,T):=(\psi_{+,T_1}\circ\psi_{-,T_2})(x).
\]
With $\DSt{2}$ partitioned into its rows, define the partitions $\mathcal Y_+$ and $\mathcal Y_-$ of $\R^a\times\DSt{2}$ by component pullback (\lk{definition.13.2.9}{Definition\nobreakspace 13.2.9\null }):
\[
  \mathcal Y_\pm:=(H_\pm,\pr_{\DSt{2}})^*(Y\times\DSt{2}).
\]
\end{construction}

\begin{lemma}[The cut-collapse families are tame and represent the exact cut cocone]
\label{lem:gnerve-cut-translation-families}
Let $a\geq1$, let $r\in\{1,\ldots,a\}$, let $Y\in\Past(\FlagR{a})$ have a strong transverse cut $(0,\varepsilon)$ in direction $x_r$ with cut collapses $\psi_{\pm,s}$, maps $H_\pm$ and families $\mathcal Y_\pm$ (\lk{construction.25.6.1}{Construction\nobreakspace 25.6.1\null }), and let $\Lambda_Y\geq0$ be such that $Y$ is $\Lambda_Y$-tame (\lk{definition.24.1.12}{Definition\nobreakspace 24.1.12\null }, \lk{corollary.24.1.15}{Corollary\nobreakspace 24.1.15\null }).
\begin{enumerate}[label=\textup{(\roman*)}]
  \item\ilb{item:gnerve-cut-translation-families-commutation}
  For all $s,t\in[0,1]$, $\psi_{-,s}$ fixes $\{x_r\leq\tfrac{3\varepsilon}{4}\}$ and preserves $\{x_r\geq\tfrac{3\varepsilon}{4}\}$, while $\psi_{+,t}$ fixes $\{x_r\geq-\tfrac{3\varepsilon}{4}\}$ and preserves $\{x_r\leq-\tfrac{3\varepsilon}{4}\}$.
  Consequently, $\psi_{-,s}\circ\psi_{+,t}=\psi_{+,t}\circ\psi_{-,s}$, and $\mathcal Y_+$ agrees with $\mathcal Y_-$ on the face $\{T_1=T_2\}$ of $\DSt{2}$.
  The maps $(x,s)\mapsto\psi_{-,s}(x)$ and $(x,t)\mapsto\psi_{+,t}(x)$ are PL, hence jointly continuous, on $\R^a\times[0,1]$.
  For every $T\in\DSt{2}$, the fibre of $\mathcal Y_\pm$ over $T$ is $H_\pm(-,T)^*Y$.
  \item\ilb{item:gnerve-cut-translation-families-tameness}
  The families $\mathcal Y_+$ and $\mathcal Y_-$ lie in $\Past_{\mathrm{tame},\Lambda_Y}^+(\FlagR{a}\times\DSt{2})$.
  \item\ilb{item:gnerve-cut-translation-families-glued-family-realizes-cocone}
  Writing $\mathcal Y_{\mathrm{diag}}$ for the common restriction of $\mathcal Y_+$ and $\mathcal Y_-$ to $\{T_1=T_2\}$, the glued family $\mathcal Y_\square:=\mathcal Y_+\cup_{d_1}\mathcal Y_-$ represents the exact cut cocone $\mathcal C(Y,0,\varepsilon)$ (\lk{definition.19.8.5}{Definition\nobreakspace 19.8.5\null }) in $\PastR[+]{a}$.
\end{enumerate}
\end{lemma}
\begin{proof}[prf:gnerve-cut-translation-families]
\emph{Assertion~\lk{section*.2970}{\textup{{\textup  {(i)}}\null }}.}
On $[2^{-j-1},2^{-j}]$ ($j\geq0$), the affine function $\ell(s)=3\cdot 2^j-1-2^{2j+1}s$ decreases from $2^{j+1}-1$ at $2^{-j-1}$ to $2^j-1$ at $2^{-j}$, so $\ell$ is continuous and decreasing on $(0,1]$ with $\ell(1)=0$ and $\lim_{s\to0^+}\ell(s)=\infty=\ell(0)$.
If $x_r\leq\tfrac{3\varepsilon}{4}$, then $\clamp_{[0,\ell(s)]}(x_r-\tfrac{3\varepsilon}{4})=0$, so $\psi_{-,s}(x)=x$.
If $x_r\geq\tfrac{3\varepsilon}{4}$, then $0\leq\clamp_{[0,\ell(s)]}(x_r-\tfrac{3\varepsilon}{4})\leq x_r-\tfrac{3\varepsilon}{4}$, so $\psi_{-,s}(x)_r\geq\tfrac{3\varepsilon}{4}$.
By negation, $\psi_{+,t}$ fixes $\{x_r\geq-\tfrac{3\varepsilon}{4}\}$ and preserves $\{x_r\leq-\tfrac{3\varepsilon}{4}\}$.
So each of the two collapses preserves the half-space on which the other may differ from the identity, and $\psi_{-,s}$ and $\psi_{+,t}$ commute.
Hence $H_+=H_-$ over $\{T_1=T_2\}$.
The agreement of $\mathcal Y_\pm$ on this face and the formula for the fibres now follow from \lk{section*.1381}{Lemma\nobreakspace 13.3.3\null \nobreakspace\textup{{\textup  {(i)}}\null }}.

Let $A>0$.
On $\{\abs{x_r}\leq A\}$ both collapses weakly decrease $\abs{x_r}$, so we may replace $\ell(u)$ by $\min\{\ell(u),A+1\}$ in each collapse and in their composites.
This function of $u\in[0,1]$ is constant near $0$ and has finitely many affine pieces.
Hence $(x,s)\mapsto\psi_{-,s}(x)$ and $(x,t)\mapsto\psi_{+,t}(x)$ are PL, and so are $H_\pm$ (\lk{section*.1241}{Lemma\nobreakspace 11.1.13\null \nobreakspace\textup{{\textup  {(ii)}}\null }}).

\emph{Assertion~\lk{section*.2971}{\textup{{\textup  {(ii)}}\null }}, Step~1: A formula for $H_\pm$.}
Put $(u_1,u_{-1}):=(T_1,T_2)$ for $\mathcal Y_+$ and $(u_1,u_{-1}):=(T_2,T_1)$ for $\mathcal Y_-$.
By~\lk{section*.2970}{\textup{{\textup  {(i)}}\null }}, $H_\pm(x,T)=(\psi_{-,u_1}\circ\psi_{+,u_{-1}})(x)$, so for $\sigma\in\{1,-1\}$ and $\sigma x_r\geq\tfrac{3\varepsilon}{4}$,
\[
  \sigma H_\pm(x,T)_r=\frac{3\varepsilon}{4}+\max\Bigl\{0,\,\sigma x_r-\frac{3\varepsilon}{4}-\ell(u_\sigma)\Bigr\},
\]
where the maximum is $0$ if $u_\sigma=0$.
In particular, every $y=H_\pm(x,T)$ with $\sigma y_r>\tfrac{3\varepsilon}{4}$ satisfies
\begin{equation}\label{eq:gnerve-cut-release}
  u_\sigma>0
  \qquad\text{and}\qquad
  y=x-\sigma\ell(u_\sigma)e_r.
\end{equation}

\emph{Step~2: $\mathcal Y_\pm$ is a triangulated partition.}
Choose a finite hyperplane arrangement refining $Y$ (\lk{proposition.24.1.10}{Proposition\nobreakspace 24.1.10\null }, \lk{lemma.24.1.5}{Lemma\nobreakspace 24.1.5\null }).
Subdivide a locally finite triangulation on which $H_\pm$ is simplexwise affine by the inverse images of the arrangement hyperplanes and by the faces defining the directed rows.
These subdivisions agree on shared faces and give a locally finite complex of compact convex cells (\lk{proposition.A.11.5}{Proposition\nobreakspace A.11.5\null }).
Triangulate the cells using a common vertex order (\lk{proposition.A.11.13}{Proposition\nobreakspace A.11.13\null }).
Each open simplex belongs to one directed row and maps into one arrangement face, hence lies in one member of $\mathcal Y_\pm$.
So $\mathcal Y_\pm$ is a triangulated partition (\lk{definition.11.2.5}{Definition\nobreakspace 11.2.5\null }).

\emph{Step~3: $\mathcal Y_\pm$ is a $\Lambda_Y$-tame flagged-stratified family.}
Let $(x^0,T^0)\in\R^a\times\DSt{2}$, and put $y^0:=H_\pm(x^0,T^0)$.
We choose a PL function $v\colon\DSt{2}\to\R e_r$ such that for all $(x,T)$ near $(x^0,T^0)$, the points $H_\pm(x,T)$ and $x+v(T)$ lie in the same stratum of $Y$.
\begin{enumerate}[label=\textup{(\arabic*)}]
  \item If $\abs{y^0_r}<\varepsilon$, let $v$ be constant with value $y^0-x^0$.
  Near $(x^0,T^0)$ both points lie in $\{\abs{x_r}<\varepsilon\}$ and differ only in the $r$th coordinate, so they lie in the same stratum (\lk{definition.19.8.1}{Definition\nobreakspace 19.8.1\null }).
  \item If $\sigma y^0_r\geq\varepsilon$ with $\sigma\in\{1,-1\}$, choose $0<\delta<u_\sigma(T^0)$ and put $v(T):=-\sigma\ell(\max\{u_\sigma(T),\delta\})e_r$.
  Near $(x^0,T^0)$ the two points are equal by \lk{equation.25.3}{Equation\nobreakspace 25.3\null }.
\end{enumerate}
The map $\Phi(x,T):=(x+v(T),T)$ is a flag-compatible PL homeomorphism of $\R^a\times\DSt{2}$ over $\DSt{2}$ (\lk{definition.13.5.2}{Definition\nobreakspace 13.5.2\null }).
Since $Y\times\DSt{2}$ is a compact pasting family (\lk{section*.1551}{Theorem\nobreakspace 13.9.1\null \nobreakspace\textup{{\textup  {(ii)}}\null }}), $\Phi^*(Y\times\DSt{2})$ is a flagged-stratified family (\lk{proposition.13.5.3}{Proposition\nobreakspace 13.5.3\null }).
It agrees with $\mathcal Y_\pm$ near $(x^0,T^0)$ (\lk{section*.1381}{Lemma\nobreakspace 13.3.3\null \nobreakspace\textup{{\textup  {(i)}}\null }}), so $\mathcal Y_\pm$ is conical at $(x^0,T^0)$ (\lk{section*.1339}{Lemma\nobreakspace 11.5.6\null \nobreakspace\textup{{\textup  {(i)}}\null }}).
Hence $\mathcal Y_\pm$ is a conical PL stratification (\lk{definition.11.2.26}{Definition\nobreakspace 11.2.26\null }).

Let $k$ be the dimension of the stratum of $Y$ at $y^0$, and let $\varphi$ be a row chart of $Y$ at $y^0$ with slopes at most $\Lambda_Y$.
After shrinking (\lk{lemma.11.2.38}{Lemma\nobreakspace 11.2.38\null }),
\[
  (w,T,c)\longmapsto\Phi^{-1}\bigl(\varphi(w+\last_k v(T),c),T\bigr)
\]
is a row chart of $\mathcal Y_\pm$ at $(x^0,T^0)$.
Its leaves are translates of leaves of $\varphi$, so it has slopes at most $\Lambda_Y$.
By \lk{corollary.13.4.44}{Corollary\nobreakspace 13.4.44\null }, $\mathcal Y_\pm$ is a flagged-stratified family, and it is $\Lambda_Y$-tame.
Its relative dimension at $(x,T)$ is the dimension of the stratum of $Y$ at $H_\pm(x,T)$.

\emph{Step~4: $\mathcal Y_\pm$ is an escape family.}
Every component-refined fibre of $\mathcal Y_\pm$ is flagged-stratified (\lk{section*.1550}{Theorem\nobreakspace 13.9.1\null \nobreakspace\textup{{\textup  {(i)}}\null }}).
It is finite polyhedral, since $Y$ is finite polyhedral and $H_\pm(-,T)$ is affine on each of at most five intervals in $x_r$ (\lk{definition.24.1.2}{Definition\nobreakspace 24.1.2\null }, \lk{proposition.24.1.10}{Proposition\nobreakspace 24.1.10\null }).
Hence it is flag-compact by \lk{theorem.24.1.8}{Theorem\nobreakspace 24.1.8\null }.

Let $S$ be a row of $\DSt{2}$ and $0\leq d\leq a$.
We show that $(\last_d,\pr_S)\colon(\mathcal Y_\pm)_S^{\leq d}\to\R^d\times S$ is proper.
Let $K\subseteq\R^d\times S$ be compact, let $R_Y>0$ be an end radius of $Y$, and let $(x,T)\in(\mathcal Y_\pm)_S^{\leq d}$ map into $K$.
Then $y:=H_\pm(x,T)$ lies in $Y^{\leq d}\subseteq[-R_Y,R_Y]^{a-d}\times\R^d$ (\lk{section*.2054}{Proposition\nobreakspace 16.4.1\null \nobreakspace\textup{{\textup  {(ii)}}\null }}).
The coordinates $x_j$ with $j>a-d$ are bounded on the inverse image of $K$, and $\abs{x_j}=\abs{y_j}\leq R_Y$ for $j\leq a-d$ with $j\neq r$.

Suppose $r\leq a-d$.
If $\abs{y_r}<\varepsilon$, then the stratum of $Y$ at $y$ would contain an open segment parallel to $e_r$ (\lk{definition.19.8.1}{Definition\nobreakspace 19.8.1\null }).
Its dimension $k$ satisfies $r\leq a-d\leq a-k$, so this would contradict the local injectivity of $\last_k\colon\Str^{a-k}(Y)\to\R^k$ (\lk{section*.2053}{Proposition\nobreakspace 16.4.1\null \nobreakspace\textup{{\textup  {(i)}}\null }}).
Hence $\sigma y_r\geq\varepsilon$ for some $\sigma\in\{1,-1\}$, and \lk{equation.25.3}{Equation\nobreakspace 25.3\null } gives
\[
  u_\sigma(T)>0
  \qquad\text{and}\qquad
  \abs{x_r}\leq R_Y+\ell(u_\sigma(T)).
\]
Each of $T_1$ and $T_2$ is either zero on $S$ or positive on $S$ (\lk{lemma.13.4.2}{Lemma\nobreakspace 13.4.2\null }).
So $u_\sigma$ has a positive lower bound on the compact set $\pr_S(K)$, and $x_r$ is bounded.

Thus the inverse image of $K$ lies in a compact subset of $\R^a\times S$.
It is closed, because $(\mathcal Y_\pm)_S^{\leq d}$ is closed in $\R^a\times S$ (\lk{lemma.13.4.46}{Lemma\nobreakspace 13.4.46\null }), so it is compact.
By \lk{definition.13.6.4}{Definition\nobreakspace 13.6.4\null } and \lk{notation.24.1.13}{Notation\nobreakspace 24.1.13\null }, $\mathcal Y_\pm\in\Past_{\mathrm{tame},\Lambda_Y}^+(\FlagR{a}\times\DSt{2})$.

\emph{Assertion~\lk{section*.2972}{\textup{{\textup  {(iii)}}\null }}, Step~1: $\mathcal Y_\pm$ is constant near the cut boxes.}
Fix $M>\max\{R_Y,\varepsilon\}+2$, let $B_0\boxin B_\pm\boxin D$ be the boxes of the cut $(0,\varepsilon)$ (\lk{construction.19.8.2}{Construction\nobreakspace 19.8.2\null }), and write $(C_0,C_1,C_2):=(B_0,B_\pm,D)$.
Choose $0<\eta<\min\{\tfrac\varepsilon8,M-2-R_Y\}$.
Then $H_\pm(x,T)=x$ for $(x,T)\in C_m^{+\eta}\times\Delta^{[m,2]}$:
\begin{enumerate}[label=\textup{(\arabic*)}]
  \item For $m=0$, $\abs{x_r}\leq\tfrac{3\varepsilon}{8}$.
  \item For $m=1$, $T_1=1$ and $\ell(1)=0$, so $H_\pm(x,T)=\psi_{\pm,T_2}(x)$, and $\pm x_r\geq-\tfrac{5\varepsilon}{8}$.
  \item For $m=2$, $T_1=T_2=1$.
\end{enumerate}
By \lk{section*.1381}{Lemma\nobreakspace 13.3.3\null \nobreakspace\textup{{\textup  {(i)}}\null }}, $\mathcal Y_\pm$ and $Y\times\DSt{2-m}$ agree on $C_m^{+\eta}\times\Delta^{[m,2]}$.
In particular (\lk{notation.17.1.16}{Notation\nobreakspace 17.1.16\null }),
\begin{equation}\label{eq:gnerve-cut-box-restriction}
  \mathcal Y_\pm\|_{C_m\times\Delta^{[m,2]}}=(Y\times\DSt{2-m})\|_{C_m}.
\end{equation}

\emph{Step~2: $((B_0\boxin B_\pm\boxin D),\mathcal Y_\pm)$ is a vertex of $(\CoreCh_2)_0$.}
We verify the conditions of \lk{definition.19.2.1}{Definition\nobreakspace 19.2.1\null }.
The boxes $C_0,C_1,C_2$ are collared with width $\eta$ in the constant families $Y\times\DSt{2-m}$ (\lk{section*.2390}{Lemma\nobreakspace 19.8.3\null \nobreakspace\textup{{\textup  {(i)}}\null }}).
Since these collars lie in $C_m^{+\eta}$, Step~1 gives \textup{(S-Col)}.
Now \textup{(S-Box)} follows from \lk{equation.25.4}{Equation\nobreakspace 25.4\null } and \lk{section*.2089}{Lemma\nobreakspace 17.1.29\null \nobreakspace\textup{{\textup  {(ii)}}\null }}.

For \textup{(S-Esc)}, put $V_m:=H_\pm(-,e_m)^*Y$, the fibre of $\mathcal Y_\pm$ over $e_m$, and $F_m:=V_m\|_{C_m}$.
Join a point to its clamp in $C_m$ by clamping one coordinate at a time.
The map $H_\pm(-,e_m)$ sends each of these segments to a segment parallel to an axis, possibly constant.
This image either is parallel to $e_r$ and lies in $\{\abs{x_r}<\varepsilon\}$, or is parallel to some $e_j$ and lies in $\{x_j>R_Y\}$ or in $\{x_j<-R_Y\}$.
In both cases it lies in one stratum of $Y$.
So the original segment lies in one member of $V_m$, and $V_m$ is clamp-invariant beyond $C_m$ (\lk{definition.17.1.36}{Definition\nobreakspace 17.1.36\null }).
The continuation $\operatorname{ext}(F_m)$ is clamp-invariant beyond $C_m$ as well (\lk{section*.2103}{Lemma\nobreakspace 17.1.39\null \nobreakspace\textup{{\textup  {(i)}}\null }}), and $C_m$ is collared in both partitions (\lk{lemma.17.1.33}{Lemma\nobreakspace 17.1.33\null }).
Both restrict to $F_m$ on $C_m$ (\lk{construction.17.1.32}{Construction\nobreakspace 17.1.32\null }), so $V_m=\operatorname{ext}(F_m)$ by \lk{lemma.17.1.38}{Lemma\nobreakspace 17.1.38\null }.

\emph{Step~3: The square.}
The two vertices of Step~2 have the common $d_1$-face $((B_0\boxin D),\mathcal Y_{\mathrm{diag}})$.
By \lk{equation.25.4}{Equation\nobreakspace 25.4\null } and \lk{section*.2331}{Lemma\nobreakspace 19.2.4\null \nobreakspace\textup{{\textup  {(i)}}\null }}, each of their staircase evaluations is constant in the directed degree and equals the corresponding restriction of
\[
  \bigl((B_0\boxin B_\pm\boxin D),Y\|_D\bigr)\in(\sNest_{0,2})_0.
\]
These evaluations are compatible with the common face (\lk{section*.2332}{Lemma\nobreakspace 19.2.4\null \nobreakspace\textup{{\textup  {(ii)}}\null }}).
The displayed nested boxes define the square of box zooms of \lk{lemma.19.8.4}{Lemma\nobreakspace 19.8.4\null }.
By \lk{construction.19.2.5}{Construction\nobreakspace 19.2.5\null } and \lk{theorem.19.6.1}{Theorem\nobreakspace 19.6.1\null }, $\mathcal Y_\square$ represents the same square, which is $\mathcal C(Y,0,\varepsilon)$ (\lk{definition.19.8.5}{Definition\nobreakspace 19.8.5\null }).
\end{proof}

\begin{lemma}[Slab product structure and stratum dimensions under cut collapses]
\label{lem:gnerve-cut-collapse-dimension}
Let $a\geq1$, $b\geq0$, $N=a+b$, and $r\in\{1,\ldots,a\}$, let $Y\in\Past(\FlagR{a})$ have a strong transverse cut $(0,\varepsilon)$ in direction $x_r$ with cut collapses $\psi_{-,s},\psi_{+,t}$ (\lk{construction.25.6.1}{Construction\nobreakspace 25.6.1\null }), let $Z\in\Past(\FlagR{b})$, and let $M\in\mathrm{GL}_N(\R)$.
Put $W:=M(Z\times Y)$, $U_{\mathrm{slab}}:=M(\R^b\times\{x\in\R^a:\abs{x_r}<\varepsilon\})$, and $F:=M(\R^b\times\{x\in\R^a:x_r=0\})\subset U_{\mathrm{slab}}$, and for $(s,t)\in[0,1]^2$ set
\[
  H_{s,t}:=M\circ\bigl(\id_{\R^b}\times(\psi_{-,s}\circ\psi_{+,t})\bigr)\circ M^{-1}\colon\R^N\longrightarrow\R^N,
  \qquad
  W_{s,t}:=H_{s,t}^*W.
\]
\begin{enumerate}[label=\textup{(\roman*)}]
  \item\ilb{item:gnerve-cut-collapse-dimension-slab}
  If $W\in\PLStrat$, then $F$ with the induced partition lies in $\PLStrat$, and the restriction $\Gamma\colon F\times(-\varepsilon,\varepsilon)\xrightarrow{\cong}U_{\mathrm{slab}}$ of $\Gamma_{\mathrm{glob}}(w,u)=w+uM(e_{b+r})$ is a stratified PL isomorphism.
  \item\ilb{item:gnerve-cut-collapse-dimension-stratum-dimensions}
  If $W$ and $W_{s,t}$ lie in $\PLStrat$, then $d_W(H_{s,t}(z))=d_{W_{s,t}}(z)$ for every $z\in\R^N$.
\end{enumerate}
\end{lemma}
\begin{proof}[prf:gnerve-cut-collapse-dimension]
\emph{Assertion~\lk{section*.2974}{\textup{{\textup  {(i)}}\null }}.}
The map $\Gamma_{\mathrm{glob}}\colon F\times\R\xrightarrow{\cong}\R^N$, $(w,u)\mapsto w+uM(e_{b+r})$, is a global PL homeomorphism restricting to $\Gamma\colon F\times(-\varepsilon,\varepsilon)\xrightarrow{\cong}U_{\mathrm{slab}}$.
Because $W|_{U_{\mathrm{slab}}}\in\PLStrat$ (\lk{lemma.11.2.36}{Lemma\nobreakspace 11.2.36\null }) satisfies $\Gamma((S\cap F)\times(-\varepsilon,\varepsilon))=S$ for every stratum $S$ of $W|_{U_{\mathrm{slab}}}$, \lk{corollary.11.3.10}{Corollary\nobreakspace 11.3.10\null } places $F\in\PLStrat$ and makes $\Gamma$ a stratified PL isomorphism.

\emph{Assertion~\lk{section*.2975}{\textup{{\textup  {(ii)}}\null }}.}
Fix $(s,t)\in[0,1]^2$, and put $-\varepsilon-\infty:=-\infty$ and $\varepsilon+\infty:=+\infty$.
Consider the five open subsets of $\R^N$:
\begin{equations*}[rL]
  O_1&=M\bigl(\R^b\times\{x\in\R^a:x_r<-\tfrac{3\varepsilon}{4}-\ell(t)\}\bigr),\\
  O_2&=M\bigl(\R^b\times\{x\in\R^a:-\tfrac{3\varepsilon}{4}<x_r<\tfrac{3\varepsilon}{4}\}\bigr),\\
  O_3&=M\bigl(\R^b\times\{x\in\R^a:x_r>\tfrac{3\varepsilon}{4}+\ell(s)\}\bigr),\\
  O_4&=M\bigl(\R^b\times\{x\in\R^a:-\varepsilon-\ell(t)<x_r<-\tfrac{\varepsilon}{2}\}\bigr),\\
  O_5&=M\bigl(\R^b\times\{x\in\R^a:\tfrac{\varepsilon}{2}<x_r<\varepsilon+\ell(s)\}\bigr),
\end{equations*}
where $O_1=\varnothing$ when $t=0$ and $O_3=\varnothing$ when $s=0$.
When $t>0$, we have $-\varepsilon-\ell(t)<-\tfrac{3\varepsilon}{4}-\ell(t)\leq-\tfrac{3\varepsilon}{4}<-\tfrac{\varepsilon}{2}$, so $O_1\cup O_4=M(\R^b\times\{x\in\R^a:x_r<-\tfrac{\varepsilon}{2}\})$; when $t=0$, we already have $O_4=M(\R^b\times\{x\in\R^a:x_r<-\tfrac{\varepsilon}{2}\})$.
By negation in $x_r$, $O_5\cup O_3=M(\R^b\times\{x\in\R^a:x_r>\tfrac{\varepsilon}{2}\})$ for every $s\in[0,1]$.
Since $O_2$ covers $M(\R^b\times\{x\in\R^a:-\tfrac{\varepsilon}{2}\leq x_r\leq\tfrac{\varepsilon}{2}\})$, the open sets $O_1,\ldots,O_5$ cover $\R^N$.

On each nonempty one of $O_1$, $O_2$, and $O_3$, the map $H_{s,t}$ is translation by $\ell(t)M(e_{b+r})$, the identity, and translation by $-\ell(s)M(e_{b+r})$, respectively, mapping it PL-homeomorphically onto an open subset of $\R^N$, hence preserving stratum dimension (\lk{lemma.11.2.36}{Lemma\nobreakspace 11.2.36\null }, \lk{section*.1383}{Lemma\nobreakspace 13.3.3\null \nobreakspace\textup{{\textup  {(iii)}}\null }}).
Writing $z=M(z',x)\in\R^N$ with $(z',x)\in\R^b\times\R^a$, on $O_4$ we have $\psi_{+,t}(x)_r\in(-\varepsilon,-\tfrac{\varepsilon}{2})$ and $\psi_{-,s}$ fixes $\{x_r\leq\tfrac{3\varepsilon}{4}\}$ (\lk{section*.2970}{Lemma\nobreakspace 25.6.2\null \nobreakspace\textup{{\textup  {(i)}}\null }}), so $H_{s,t}(O_4)\subseteq U_{\mathrm{slab}}$; by negation in $x_r$, $H_{s,t}(O_5)\subseteq U_{\mathrm{slab}}$.
Let $S$ be a stratum of $W$ meeting $U_{\mathrm{slab}}$.
Every connected component $C$ of $S\cap U_{\mathrm{slab}}$ is a stratum of $W|_{U_{\mathrm{slab}}}$ that is open in $S\cap U_{\mathrm{slab}}$ (\lk{lemma.11.2.36}{Lemma\nobreakspace 11.2.36\null }, \lk{section*.1296}{Proposition\nobreakspace 11.2.31\null \nobreakspace\textup{{\textup  {(i)}}\null }}), so $\dim C=\dim S$ and $C=\Gamma(S'\times(-\varepsilon,\varepsilon))$ for a stratum $S'$ of $F$ with $\dim S'+1=\dim S$.
Because $H_{s,t}$ is continuous with $H_{s,t}(O_4)\subseteq U_{\mathrm{slab}}$ and acts on $O_4$ in the $\Gamma_{\mathrm{glob}}$-coordinates by $(w,u)\mapsto(w,\psi_{+,t}(ue_r)_r)$, the open subset
\[
  H_{s,t}^{-1}(C)\cap O_4=\Gamma_{\mathrm{glob}}\bigl(S'\times(-\varepsilon-\ell(t),-\tfrac{\varepsilon}{2})\bigr)
\]
is connected and open in $H_{s,t}^{-1}(S)\cap O_4$; as $C$ varies, these sets partition $H_{s,t}^{-1}(S)\cap O_4$ into its connected components.
By negation in $x_r$, $H_{s,t}^{-1}(C)\cap O_5=\Gamma_{\mathrm{glob}}(S'\times(\tfrac{\varepsilon}{2},\varepsilon+\ell(s)))$ partitions $H_{s,t}^{-1}(S)\cap O_5$ into its connected components.
Since $W_{s,t}=H_{s,t}^*W\in\PLStrat$, each such component is an open subset of a stratum of $W_{s,t}$ (\lk{lemma.11.2.36}{Lemma\nobreakspace 11.2.36\null }, \lk{definition.13.2.9}{Definition\nobreakspace 13.2.9\null }) of dimension $\dim S'+1=\dim S$.
Hence $d_W(H_{s,t}(z))=d_{W_{s,t}}(z)$ for every $z\in\R^N$.
\end{proof}

\begin{theorem}[Seifert--van Kampen descent of geometric Day convolution to $\Seg(\Theta)$]
\label{thm:gnerve-svk-descent}
Let $\otimes_{\mathrm{Day}}$ be the associative Day convolution monoidal structure on $\PSh(\Mol_\omega^+)$ induced by $(\Mol_\omega^+,\otimes^{\mathrm{geo}},c_0)$ (\lk{construction.24.5.7}{Construction\nobreakspace 24.5.7\null }, \lk{proposition.25.2.7}{Proposition\nobreakspace 25.2.7\null }, \lk{proposition.A.7.4}{Proposition\nobreakspace A.7.4\null }).
\begin{enumerate}[label=\textup{(\roman*)}]
  \item\ilb{item:gnerve-svk-descent-tensor-products-preserve-binary-composite-cocones}
  Let $P_0\inertto P_-,P_+\inertto P$ be a binary composite cocone in $\Mol_a^+$ for $a\geq1$, and let $Q\in\Mol_b^+$ for $b\geq0$.
  Regard these objects as stable via the stage inclusions.
  The square in $\Mol_\omega^+$
  \[
    \dg{206}{143.63959pt}{28.04626pt}{28.04626pt}
  \]
  maps under $\Lseg_{\Mol_\omega^+}\circ \yo\colon\Mol_\omega^+\to\Seg(\Theta)$ to a pushout square in $\Seg(\Theta)$.
  The same holds for $Q\otimes^{\mathrm{geo}}(-)$.
  \item\ilb{item:gnerve-svk-descent-induced-geometric-monoidal-segal-localization}
  The Segal localization $\Lseg_{\Mol_\omega^+}\colon\PSh(\Mol_\omega^+)\to\Seg(\Mol_\omega^+)\simeq\Seg(\Theta)$ is compatible with $\otimes_{\mathrm{Day}}$, inducing a monoidal structure $(\Seg(\Theta),\otimes^{\mathrm{geo}},c_0)$ preserving small colimits separately in each variable, for which $\Lseg_{\Mol_\omega^+}\circ \yo\colon(\Mol_\omega^+,\otimes^{\mathrm{geo}},c_0)\to(\Seg(\Theta),\otimes^{\mathrm{geo}},c_0)$ is strong monoidal.
\end{enumerate}
\end{theorem}
\begin{proof}[prf:gnerve-svk-descent]
\emph{Assertion~\lk{section*.2977}{\textup{{\textup  {(i)}}\null }}, Step~1: A square $W_\square$ in dimension $N:=a+b$ representing the product square.}
By \lk{section*.2403}{Lemma\nobreakspace 19.8.9\null \nobreakspace\textup{{\textup  {(ii)}}\null }} and \lk{section*.2397}{Lemma\nobreakspace 19.8.7\null \nobreakspace\textup{{\textup  {(i)}}\null }}, the given cocone is equivalent to the image under $\mol$ of the cut cocone $\mathcal C(Y,0,\varepsilon)$ of some $Y\in\Past(\FlagR{a})$ in some direction $x_r$.
Let $Z\in\Past(\FlagR{b})$ represent $Q$ (\lk{theorem.19.7.2}{Theorem\nobreakspace 19.7.2\null }).
By \lk{lemma.25.6.2}{Lemma\nobreakspace 25.6.2\null }, the families $\mathcal Y_\pm$ of \lk{construction.25.6.1}{Construction\nobreakspace 25.6.1\null } are tame, agree on $\{T_1=T_2\}$, and represent $\mathcal C(Y,0,\varepsilon)$.
The constant family $\mathcal Z:=Z\times\DSt{2}$ is tame as well (\lk{section*.1551}{Theorem\nobreakspace 13.9.1\null \nobreakspace\textup{{\textup  {(ii)}}\null }} and \lk{corollary.24.1.15}{Corollary\nobreakspace 24.1.15\null } for $b\geq1$, \lk{convention.24.2.7}{Convention\nobreakspace 24.2.7\null } for $b=0$).
By \lk{section*.2761}{Proposition\nobreakspace 24.2.38\null \nobreakspace\textup{{\textup  {(i)}}\null }} and \lk{lemma.24.2.36}{Lemma\nobreakspace 24.2.36\null }, choose $h_1\in\mathrm{Up}_a^{>0}$ and $h_2\in\mathrm{Up}_b^{>0}$ such that for the flag-positive frames $A_1=\Pasc_a h_1$ and $A_2=\Pasc_b h_2$, the families $A_1\mathcal Y_\pm$ and $A_2\mathcal Z$ are alternating.

Fix $A\in\mathrm{GL}^{>0}(\FlagR{N},\R^N)$, write points of $\R^N$ as $(z',x)\in\R^b\times\R^a$, and put $\sigma(z',x):=(x,z')$.
Define
\[
  M:=
  \begin{cases}
    A^{-1}(A_2\oplus A_1) & \text{for }-\otimes^{\mathrm{geo}}Q,\\
    A^{-1}(A_1\oplus A_2)\,\sigma & \text{for }Q\otimes^{\mathrm{geo}}-,
  \end{cases}
  \qquad
  W:=M(Z\times Y),
  \qquad
  W_{\Delta_\pm}:=M(\mathcal Z\times_{\DSt{2}}\mathcal Y_\pm).
\]
Then $W_{\Delta_\pm}$ is the image under $A^{-1}$ of the product of the alternating inputs $A_1\mathcal Y_\pm$ and $A_2\mathcal Z$ in the order of the tensor product (\lk{notation.24.2.26}{Notation\nobreakspace 24.2.26\null }, \lk{section*.2695}{Lemma\nobreakspace 24.1.17\null \nobreakspace\textup{{\textup  {(ii)}}\null }}).
So $W_{\Delta_\pm}$ is a tame escape family, and $W_{\Delta_+}$ and $W_{\Delta_-}$ have the same $d_1$-face (\lk{proposition.24.2.27}{Proposition\nobreakspace 24.2.27\null }, \lk{lemma.24.2.24}{Lemma\nobreakspace 24.2.24\null }).
By \lk{lemma.24.5.8}{Lemma\nobreakspace 24.5.8\null }, the stabilization of $W_\square:=W_{\Delta_+}\cup_{d_1}W_{\Delta_-}$ represents the product square.

The edges of the given cocone are inert, so by \lk{theorem.25.1.4}{Theorem\nobreakspace 25.1.4\null } each edge of the product square has an inert representative in dimension $N$.
Since $S_N$ is fully faithful (\lk{section*.2927}{Proposition\nobreakspace 25.2.7\null \nobreakspace\textup{{\textup  {(ii)}}\null }}), this representative is equivalent to the corresponding edge of $W_\square$, which is therefore inert.

\emph{Step~2: The open cover and the maps $H_{s,t}$.}
Let $\mathcal Q$ be the poset $(\Lambda_0^2)^{\triangleright}=\{0<+,\ 0<-,\ +<\infty,\ -<\infty\}$, so that $N(\mathcal Q)=\Delta^2_+\cup_{d_1}\Delta^2_-$.
By Step~1, $W_\square$ is a map of simplicial sets $N(\mathcal Q)\to\Esc^{\Inert}_{\bullet,0}$ (\lk{definition.20.4.1}{Definition\nobreakspace 20.4.1\null }).
Identify $0,+,-,\infty$ with the points $(0,0),(1,0),(0,1),(1,1)$ of $[0,1]^2$.
Then $(s,t)=(T_1,T_2)$ on $\Delta^2_+$ and $(s,t)=(T_2,T_1)$ on $\Delta^2_-$, so by \lk{section*.2970}{Lemma\nobreakspace 25.6.2\null \nobreakspace\textup{{\textup  {(i)}}\null }} and \lk{lemma.13.3.3}{Lemma\nobreakspace 13.3.3\null }, the fibre of $W_\square$ over $(s,t)$ is
\[
  W_{s,t}:=M\bigl(Z\times(\psi_{-,s}\circ\psi_{+,t})^*Y\bigr)=H_{s,t}^*W
\]
for the maps $H_{s,t}\colon\R^N\to\R^N$ of \lk{lemma.25.6.3}{Lemma\nobreakspace 25.6.3\null }.
These fibres are escaping pasting diagrams (\lk{section*.1552}{Theorem\nobreakspace 13.9.1\null \nobreakspace\textup{{\textup  {(iii)}}\null }}), hence lie in $\PLStrat$, and \lk{section*.2975}{Lemma\nobreakspace 25.6.3\null \nobreakspace\textup{{\textup  {(ii)}}\null }} gives
\begin{equation}\label{eq:gnerve-svk-dimension}
  d_W(H_{s,t}(z))=d_{W_{s,t}}(z)
  \qquad(z\in\R^N).
\end{equation}

Let $v(z)$ be the coordinate $x_r$ of $M^{-1}z=(z',x)$, and choose $\eta$ with $\tfrac{3\varepsilon}{4}<\eta<\varepsilon$.
Put
\[
  V_-:=\{v<\eta\},
  \qquad
  V_+:=\{v>-\eta\},
  \qquad
  V_0:=V_-\cap V_+,
  \qquad
  V_\infty:=\R^N.
\]
By \lk{lemma.11.2.36}{Lemma\nobreakspace 11.2.36\null } and \lk{lemma.20.3.4}{Lemma\nobreakspace 20.3.4\null }, each $(V_q,d_W|_{V_q})$ is conically $[N]$-stratified.
The map $H_{s,t}$ changes only the coordinate $v$.
Since $\ell(0)=\infty$ and $\ell(1)=0$, its values at the vertices $0,+,-,\infty$ replace $v$ by
\[
  \clamp_{[-3\varepsilon/4,\,3\varepsilon/4]}(v),
  \qquad
  \max\{v,-\tfrac{3\varepsilon}{4}\},
  \qquad
  \min\{v,\tfrac{3\varepsilon}{4}\},
  \qquad
  v.
\]

\emph{Step~3: $\Exit_N(W_\square)\simeq(\Exit(V_q,W))_{q\in\mathcal Q}$.}
For $\tau=(q_0\leq\cdots\leq q_m)\in N(\mathcal Q)_m$ and $u\in\abs{\Delta^m}$, put $H_\tau(z,u):=H_{s,t}(z)$ with $(s,t):=\sum_ju_jq_j$.
The maps $H_\tau$ are continuous by \lk{section*.2970}{Lemma\nobreakspace 25.6.2\null \nobreakspace\textup{{\textup  {(i)}}\null }}.
By \lk{corollary.20.5.4}{Corollary\nobreakspace 20.5.4\null }, it suffices to verify the conditions of \lk{definition.20.4.7}{Definition\nobreakspace 20.4.7\null } for $X_q=(V_q,d_W|_{V_q})$:
\begin{enumerate}[label=\textup{(\arabic*)}]
  \item Condition~\lk{section*.2446}{\textup{{\textup  {(1)}}\null }} holds because $u\mapsto\sum_ju_jq_j$ is natural in $\tau$ (\lk{lemma.11.4.9}{Lemma\nobreakspace 11.4.9\null }).
  \item Condition~\lk{section*.2447}{\textup{{\textup  {(2)}}\null }} is \lk{equation.25.5}{Equation\nobreakspace 25.5\null }.
  \item For~\lk{section*.2448}{\textup{{\textup  {(3)}}\null }}, let $u\in\Row_j^m$.
  Only vertices $q_i\leq q_j$ have positive coefficients, so $t=0$ if $q_j\in\{0,+\}$, and $s=0$ if $q_j\in\{0,-\}$.
  Since $\psi_{+,0}$ and $\psi_{-,0}$ have images $\{x_r\geq-\tfrac{3\varepsilon}{4}\}$ and $\{x_r\leq\tfrac{3\varepsilon}{4}\}$ and commute with the other collapse, $H_{s,t}(\R^N)\subseteq V_{q_j}$.
  \item For~\lk{section*.2449}{\textup{{\textup  {(4)}}\null }}, write $W_q:=W_{s,t}$ for $q=(s,t)$, let $p_q\colon(\R^N,W_q)\to(V_q,W)$ be the vertex map $H_{s,t}$, and let $j_q\colon V_q\hookrightarrow\R^N$ be the inclusion.
  Put $h(z,\lambda):=(1-\lambda)z+\lambda p_q(z)$ for $\lambda\in[0,1]$.
  A clamp is constant on the segment from a point to its image, so $p_q(h(z,\lambda))=p_q(z)$, and $h$ preserves $d_{W_q}$ by \lk{equation.25.5}{Equation\nobreakspace 25.5\null }.
  If $p_q$ moves a point $z\in V_q$, then the segment from $z$ to $p_q(z)$ lies in $V_q\cap\{\abs{v}<\varepsilon\}$ and is parallel to $M(e_{b+r})$, so $d_W$ is constant on it (\lk{section*.2974}{Lemma\nobreakspace 25.6.3\null \nobreakspace\textup{{\textup  {(i)}}\null }}).
  Hence $h$ restricts to a homotopy of $V_q$ preserving $d_W$, and $d_{W_q}(j_q(z))=d_W(p_q(z))=d_W(z)$ for $z\in V_q$.
  So $p_q$ and $j_q$ are inverse homotopy equivalences through maps preserving dimensions, and $\Exit(p_q)$ is an equivalence by \lk{lemma.20.3.5}{Lemma\nobreakspace 20.3.5\null }.
\end{enumerate}

\emph{Step~4: The product square becomes a pushout.}
Since $\R^N=V_-\cup V_+$, the set of $q\in\{0,+,-\}$ with $z\in V_q$ is $\{+\}$, $\{-\}$ or $\{0,+,-\}$ for every $z\in\R^N$, and each of these posets is weakly contractible.
By Step~3 and \lk{section*.2521}{Corollary\nobreakspace 20.7.7\null \nobreakspace\textup{{\textup  {(ii)}}\null }}, $\Lseg_{\PastR[+]{N}}\circ\yo$ sends $W_\square$ to a pushout square.

Let $F\in\Seg(\Mol_\omega^+)$.
Then $G:=\mol^*S_N^*F\in\Seg(\PastR[+]{N})$ (\lk{definition.25.2.1}{Definition\nobreakspace 25.2.1\null }, \lk{lemma.20.1.17}{Lemma\nobreakspace 20.1.17\null }), and naturally in $X\in\PastR[+]{N}$,
\[
  \Map\bigl(\Lseg_{\Mol_\omega^+}\yo(S_N\mol X),F\bigr)
  \simeq F(S_N\mol X)
  =G(X)
  \simeq\Map\bigl(\Lseg_{\PastR[+]{N}}\yo(X),G\bigr).
\]
So for every $F$, $\Map(-,F)$ sends the image of the product square in $\Seg(\Mol_\omega^+)$ to a pullback square.
This proves~\lk{section*.2977}{\textup{{\textup  {(i)}}\null }}.

\emph{Assertion~\lk{section*.2978}{\textup{{\textup  {(ii)}}\null }}.}
Write $L:=\Lseg_{\Mol_\omega^+}$.
The $L$-equivalences form the strongly saturated class generated by the binary composite cocone maps $\yo(P_-)\amalg_{\yo(P_0)}\yo(P_+)\to\yo(P)$ (\lk{definition.25.2.1}{Definition\nobreakspace 25.2.1\null }, \lk{lemma.25.2.2}{Lemma\nobreakspace 25.2.2\null }).
Day convolution preserves small colimits separately in each variable, and $\yo$ is strong monoidal (\lk{proposition.A.7.4}{Proposition\nobreakspace A.7.4\null }).
Let $Q\in\Mol_\omega^+$.
Since $L(-\otimes_{\mathrm{Day}}\yo(Q))$ preserves small colimits, the maps that it inverts form a strongly saturated class.
This class contains the binary composite cocone maps by~\lk{section*.2977}{\textup{{\textup  {(i)}}\null }}, hence all $L$-equivalences.
For a fixed $L$-equivalence $f$, the presheaves $X$ for which $L(f\otimes_{\mathrm{Day}}X)$ is an equivalence are closed under small colimits and include the representables, so they are all presheaves.
The same argument applies to $X\otimes_{\mathrm{Day}}f$.
Thus $L$ is compatible with $\otimes_{\mathrm{Day}}$.

By \lk{proposition.A.7.5}{Proposition\nobreakspace A.7.5\null }, $\Seg(\Mol_\omega^+)\simeq\Seg(\Theta)$ (\lk{proposition.25.2.7}{Proposition\nobreakspace 25.2.7\null }) inherits a monoidal structure for which $L$, and hence $L\circ\yo$, is strong monoidal.
Its unit is $L\yo(c_0)\simeq c_0$ (\lk{section*.2932}{Lemma\nobreakspace 25.2.8\null \nobreakspace\textup{{\textup  {(iv)}}\null }}).
Let $(F_j)$ be a small diagram in $\Seg(\Mol_\omega^+)$ and $G\in\Seg(\Mol_\omega^+)$.
Since $L$ is strong monoidal, preserves small colimits, and restricts to the identity on Segal presheaves,
\[
  \bigl(\colim_jF_j\bigr)\otimes^{\mathrm{geo}}G
  \simeq L\bigl((\colim_j^{\PSh}F_j)\otimes_{\mathrm{Day}}G\bigr)
  \simeq\colim_jL(F_j\otimes_{\mathrm{Day}}G)
  \simeq\colim_j\bigl(F_j\otimes^{\mathrm{geo}}G\bigr),
\]
where $\colim^{\PSh}$ is the colimit in $\PSh(\Mol_\omega^+)$, and likewise in the other variable.
\end{proof}

\begin{definition}[Geometric Gray cubes]
\label{def:gnerve-gray-cube}
Let $n\geq0$ and let $A\in\mathrm{GL}^{>0}(\FlagR{n},\R^n)$ (\lk{definition.24.2.3}{Definition\nobreakspace 24.2.3\null }).
Let $c_1^n$ be the stratification of $\R^n$ by the coordinate hyperplanes $\{z_i=0\}$, $1\leq i\leq n$.
The \emph{geometric Gray $n$-cube} of $A$ is $Q^{\mathrm{geo}}_n(A):=A^{-1}(c_1^n)$.
\end{definition}

\begin{lemma}[Geometric Gray cubes are tame and represent $c_1^{\otimes^{\mathrm{geo}}n}$]
\label{lem:gnerve-gray-cube-tame}
For every $n\geq0$ and every $A\in\mathrm{GL}^{>0}(\FlagR{n},\R^n)$, the geometric Gray cube $Q^{\mathrm{geo}}_n(A)$ (\lk{definition.25.6.5}{Definition\nobreakspace 25.6.5\null }) belongs to $\Past_{\mathrm{tame}}^+(\FlagR{n})_0$ and has stabilized image $S_n(Q^{\mathrm{geo}}_n(A))\simeq S_1(c_1)^{\otimes^{\mathrm{geo}}n}$.
\end{lemma}
\begin{proof}[prf:gnerve-gray-cube-tame]
Since $c_1\in\Past_{\mathrm{alt}}^+(\R^1)_0$ (\lk{corollary.24.1.15}{Corollary\nobreakspace 24.1.15\null }, \lk{lemma.24.2.28}{Lemma\nobreakspace 24.2.28\null }), the product $c_1^n$ lies in $\Past_{\mathrm{alt}}^+(\R^n)_0$ (\lk{proposition.24.2.27}{Proposition\nobreakspace 24.2.27\null }).
Hence $Q^{\mathrm{geo}}_n(A)\in\Past_{\mathrm{tame}}^+(\FlagR{n})_0$ by \lk{section*.2734}{Theorem\nobreakspace 24.2.16\null \nobreakspace\textup{{\textup  {(ii)}}\null }}.
Evaluate \lk{lemma.24.5.8}{Lemma\nobreakspace 24.5.8\null } on the $n$ copies of $c_1$, with the identity input frames and output frame $A$. The resulting equivalence identifies $S_n(Q^{\mathrm{geo}}_n(A))$ with $S_1(c_1)^{\otimes^{\mathrm{geo}}n}$.
\end{proof}

\begin{lemma}[Determinant sign formula for flag-positive matrices]
\label{lem:gnerve-tp-face-signs}
Let $n\geq1$, let $A\in\mathrm{GL}^{>0}(\FlagR{n},\R^n)$ (\lk{definition.24.2.3}{Definition\nobreakspace 24.2.3\null }), let $0\leq j<n$, let $J\subseteq\{1,\ldots,n\}$ have cardinality~$j$, and let $\epsilon\in\{-,+\}$.
Let $(x_{j+2}^0,\ldots,x_n^0)\in\R^{n-j-1}$, and let $x_{j+1}\colon(R_0,\infty)\to\R$ satisfy $\epsilon x_{j+1}(R)\to+\infty$ as $R\to+\infty$.
With the convention $\det A[\varnothing;\,\varnothing]=1$ at $j=0$, for every $R>R_0$ there is a unique point $x(R)\in\R^j\times\{x_{j+1}(R)\}\times\{(x_{j+2}^0,\ldots,x_n^0)\}$ satisfying $(Ax(R))_J=0$.
Writing $z(R)=Ax(R)$, for every $p\notin J$ with $J'=\operatorname{sort}(J\cup\{p\})$ and $r(p)=\#\{p'\in J:p'<p\}$,
\[
  z_p(R)=(-1)^{j-r(p)}\,\frac{\det A[J';\,1,\ldots,j+1]\,x_{j+1}(R)+\sum_{\ell=j+2}^n\det A[J';\,1,\ldots,j,\ell]\,x_\ell^0}{\det A[J;\,1,\ldots,j]}.
\]
In particular, for all sufficiently large $R>R_0$ and every $p\notin J$, we have $z_p(R)\neq0$ and
\[
  \operatorname{sgn}\bigl(z_p(R)\bigr)=\epsilon\,(-1)^{j-r(p)}=\epsilon\,(-1)^{\#\{p'\in J:\,p'>p\}}.
\]
\end{lemma}
\begin{proof}[prf:gnerve-tp-face-signs]
Because $\det A[J;\,1,\ldots,j]>0$ (\lk{definition.24.2.3}{Definition\nobreakspace 24.2.3\null }, with $\det A[\varnothing;\,\varnothing]=1$ for $j=0$), the linear system $(Ax)_J=0$ solves uniquely for $(x_1,\ldots,x_j)$ given $(x_{j+1}(R),x_{j+2}^0,\ldots,x_n^0)$, yielding the unique point $x(R)$.
Fix $p\notin J$; then $p$ sits at row position $r(p)+1$ in $J'=\operatorname{sort}(J\cup\{p\})$.
Evaluate the $(j+1)\times(j+1)$ determinant $\det(A[J';\,1,\ldots,j]\mid z_{J'})$ at $x(R)$ in two ways.
Expanding along column $j+1$ gives $(-1)^{j-r(p)}z_p(R)\det A[J;\,1,\ldots,j]$ (since $z_J(R)=0$), while substituting $z_{J'}=\sum_{\ell=1}^n x_\ell A[J';\,\ell]$ annihilates columns $1,\ldots,j$ and leaves $\sum_{\ell=j+1}^n x_\ell\det A[J';\,1,\ldots,j,\ell]$.
Dividing by $\det A[J;\,1,\ldots,j]>0$ yields the displayed formula for $z_p(R)$.
Both $\det A[J';\,1,\ldots,j+1]$ and $\det A[J;\,1,\ldots,j]$ are strictly positive (\lk{definition.24.2.3}{Definition\nobreakspace 24.2.3\null }), while the sum over $\ell\geq j+2$ is constant and $\epsilon x_{j+1}(R)\to+\infty$ as $R\to+\infty$.
Hence, for all sufficiently large $R>R_0$, $z_p(R)\neq0$ has sign $\epsilon(-1)^{j-r(p)}=\epsilon(-1)^{\#\{p'\in J:p'>p\}}$.
The initial-column minor signs are given by \lk{proposition.24.2.17}{Proposition\nobreakspace 24.2.17\null }.
\end{proof}

\begin{lemma}[Geometric Gray cubes are atoms]
\label{lem:gnerve-gray-cube-atom}
For every $n\geq0$ and every $A\in\mathrm{GL}^{>0}(\FlagR{n},\R^n)$, the molecule $\mol(Q^{\mathrm{geo}}_n(A))$ (\lk{definition.25.6.5}{Definition\nobreakspace 25.6.5\null }, \lk{lemma.25.6.6}{Lemma\nobreakspace 25.6.6\null }) is an $n$-atom.
\end{lemma}
\begin{proof}[prf:gnerve-gray-cube-atom]
For $n=0$, $\mol(Q^{\mathrm{geo}}_0(\id_{\R^0}))=c_0$ is a $0$-atom.
Assume $n\geq1$.
By \lk{theorem.24.1.8}{Theorem\nobreakspace 24.1.8\null }, a PL flag homeomorphism $g$ carries $Q^{\mathrm{geo}}_n(A)$ onto a compact pasting diagram $Y$. The cube's strata are the signed coordinate loci in the $A$-coordinates, so its unique $0$-stratum lies in the closure of every stratum. The same is true of $Y$, which is therefore a geometric $n$-atom (\lk{definition.14.7.2}{Definition\nobreakspace 14.7.2\null }).
By \lk{section*.1794}{Proposition\nobreakspace 14.7.21\null \nobreakspace\textup{{\textup  {(i)}}\null }} and \lk{theorem.14.9.14}{Theorem\nobreakspace 14.9.14\null }, $Y$ represents an element of the top generator space of $\ArrayR{n}_0$. The cone equivalence (\lk{section*.2026}{Theorem\nobreakspace 15.3.18\null \nobreakspace\textup{{\textup  {(ii)}}\null }}) puts $Y$ in the component of the cone on its boundary.
View this path in the escape object space (\lk{theorem.18.1.1}{Theorem\nobreakspace 18.1.1\null }). Applying $\mol$ shows that $\mol Y$ is an $n$-atom (\lk{section*.2434}{Theorem\nobreakspace 20.2.5\null \nobreakspace\textup{{\textup  {(i)}}\null }} at degree $n$). The flag homeomorphism $g$ gives a zoom equivalence $Q^{\mathrm{geo}}_n(A)\simeq Y$ (\lk{lemma.18.3.9}{Lemma\nobreakspace 18.3.9\null }, \lk{corollary.19.6.5}{Corollary\nobreakspace 19.6.5\null }), so $\mol(Q^{\mathrm{geo}}_n(A))$ is an $n$-atom.
\end{proof}

The geometric Gray cubes are Steiner's cubes: for the molecule $P_n(A)$ of $Q^{\mathrm{geo}}_n(A)$, the equivalences $\theta_{n,A}\colon P_n(A)\to\nu Q[n]$ commute with the cubical face inclusions (\lk{proposition.25.6.17}{Proposition\nobreakspace 25.6.17\null }).

\begin{notation}[Words, strata and faces of the cube]
\label{not:gnerve-cube-words}
Let $n\geq0$.
\begin{enumerate}[label=\textup{(\arabic*)}]
  \item\ilb{item:gnerve-cube-words-words}
  A \emph{word} of length~$n$ is an element $w=w_1\cdots w_n$ of the basis $\{0,1,e\}^n$ of Steiner's cube $Q[n]$ (\lk{proposition.A.8.4}{Proposition\nobreakspace A.8.4\null }).
  Its \emph{degree} is the number of slots~$a$ with $w_a=e$.
  The \emph{endpoint} of sign~$-$ is~$0$, and the endpoint of sign~$+$ is~$1$.
  \item\ilb{item:gnerve-cube-words-faces}
  Let $I\subseteq\{1,\ldots,n\}$ have $m$ elements, and let $\underline\epsilon\colon I^c\to\{-,+\}$ be a sign function on its complement.
  The face map $\delta^{\mathrm{St}}_{I,\underline\epsilon}\colon Q[m]\to Q[n]$ sends a word~$v$ of length~$m$ to the word with the endpoint of sign $\underline\epsilon(q)$ in slot $n+1-q$ for every $q\in I^c$, and with the letters of~$v$ in the remaining slots, in their order (\lk{lemma.25.3.4}{Lemma\nobreakspace 25.3.4\null }).
  For $1\leq a\leq n$ and $\epsilon\in\{-,+\}$, write $\delta^{\mathrm{St}}_{a,\epsilon}\colon Q[n-1]\to Q[n]$ for the face map with $I^c=\{n+1-a\}$ and $\underline\epsilon(n+1-a)=\epsilon$; it inserts the endpoint of sign~$\epsilon$ in slot~$a$.
  We use the same symbols for the induced functors of Steiner nerves.
  \item\ilb{item:gnerve-cube-words-strata}
  Let $A\in\mathrm{GL}^{>0}(\FlagR{n},\R^n)$ (\lk{definition.24.2.3}{Definition\nobreakspace 24.2.3\null }), and write $z=Ax$ for $x\in\R^n$.
  For a word~$w$ of length~$n$, let $E_w\subseteq\R^n$ be the stratum of $Q^{\mathrm{geo}}_n(A)$ (\lk{definition.25.6.5}{Definition\nobreakspace 25.6.5\null }) on which, for every slot~$a$,
  \[
    z_{n+1-a}<0\ \text{ if }w_a=0,
    \qquad
    z_{n+1-a}>0\ \text{ if }w_a=1,
    \qquad
    z_{n+1-a}=0\ \text{ if }w_a=e.
  \]
  Slot~$a$ is read in coordinate $n+1-a$ because the product of partitions reverses the factors (\lk{notation.24.2.26}{Notation\nobreakspace 24.2.26\null }).
  \item\ilb{item:gnerve-cube-words-generators}
  Write $(P_n(A),p_n(A))=\mol Q^{\mathrm{geo}}_n(A)$ (\lk{lemma.25.6.6}{Lemma\nobreakspace 25.6.6\null }).
  For a word~$w$ of degree~$k$, let $g_w\in\pi_0\Gen_k(P_n(A))$ be the component that corresponds to the convex stratum $E_w$ under \lk{corollary.20.6.13}{Corollary\nobreakspace 20.6.13\null }.
\end{enumerate}
\end{notation}

\begin{lemma}[Generators of the two cubes]
\label{lem:gnerve-cube-generators}
Let $n\geq0$ and $A\in\mathrm{GL}^{>0}(\FlagR{n},\R^n)$, and use \lk{notation.25.6.9}{Notation\nobreakspace 25.6.9\null }.
\begin{enumerate}[label=\textup{(\roman*)}]
  \item\ilb{item:gnerve-cube-generators-geometric}
  For every $0\leq k\leq n$, the space $\Gen_k(P_n(A))$ is discrete, and $w\mapsto g_w$ is a bijection onto it from the words of degree~$k$.
  \item\ilb{item:gnerve-cube-generators-strict}
  The category $\nu Q[n]\cong c_1^{\otimes^{\mathrm{Cam}}n}$ is free.
  For every $0\leq k\leq n$, its generators of degree~$k$ form a discrete space, and they are the atoms $\langle w\rangle$ of the words~$w$ of degree~$k$.
  \item\ilb{item:gnerve-cube-generators-faces}
  Every face map $\delta^{\mathrm{St}}_{I,\underline\epsilon}\colon\nu Q[m]\inertto\nu Q[n]$ is inert and sends $\langle v\rangle$ to $\langle\delta^{\mathrm{St}}_{I,\underline\epsilon}(v)\rangle$ for every word~$v$ of length~$m$.
\end{enumerate}
\end{lemma}
\begin{proof}[prf:gnerve-cube-generators]
\emph{Assertion~\lk{section*.2987}{\textup{{\textup  {(i)}}\null }}.}
The set $E_w$ is the solution set of linear equations and strict linear inequalities in $z=Ax$, so it is convex, and it is nonempty because $A$ is invertible.
Its codimension is the degree of~$w$.
Hence the codimension-$k$ strata of $Q^{\mathrm{geo}}_n(A)$ are the contractible sets $E_w$ with $w$ of degree~$k$, and the claim follows from \lk{corollary.20.6.13}{Corollary\nobreakspace 20.6.13\null }.

\emph{Assertion~\lk{section*.2988}{\textup{{\textup  {(ii)}}\null }}.}
The cube is a gaunt $n$-atom whose generators of degree~$k$ form a discrete space with $2^{n-k}\binom{n}{k}$ elements (\lk{corollary.4.4.7}{Corollary\nobreakspace 4.4.7\null }, \lk{lemma.25.3.4}{Lemma\nobreakspace 25.3.4\null }).
This is the number of words of degree~$k$, and the atoms $\langle w\rangle$ are pairwise distinct because $\langle w\rangle$ has top term~$w$.
So it suffices to show that every generator~$x$ of degree~$k$ is an atom.

Steiner's category $\nu Q[n]$ is composition-generated by its atoms \cite[{Theorem~5.6}]{Ste04}, so $x$ is a finite composite of atoms and of identities on atoms.
Choose such an expression with the least number of factors.
Suppose that it has at least two.
Then $x=z\circ_iy$ for two cells $y$ and $z$ with shorter expressions.
The generator $x$ is primitive (\lk{proposition.2.5.3}{Proposition\nobreakspace 2.5.3\null }, \lk{corollary.2.4.1}{Corollary\nobreakspace 2.4.1\null }), so one of $y$ and $z$ is an identity on an $i$-cell (\lk{definition.2.5.2}{Definition\nobreakspace 2.5.2\null }).
By the unit law $x$ is the other factor, which contradicts the choice of the expression.
Hence $x$ is an atom or an identity on an atom, and the second case is excluded because a primitive cell of positive dimension is not an identity.

\emph{Assertion~\lk{section*.2989}{\textup{{\textup  {(iii)}}\null }}.}
The face map is a tensor product of identities of~$c_1$ and of vertex inclusions $c_0\to c_1$ (\lk{lemma.25.3.4}{Lemma\nobreakspace 25.3.4\null }).
The vertex inclusions are inert (\lk{lemma.2.1.9}{Lemma\nobreakspace 2.1.9\null }, \lk{theorem.2.6.2}{Theorem\nobreakspace 2.6.2\null }), and tensor products of inert functors between free categories are inert (\lk{section*.417}{Theorem\nobreakspace 4.3.40\null \nobreakspace\textup{{\textup  {(ii)}}\null }}).
On complexes, $\delta^{\mathrm{St}}_{I,\underline\epsilon}$ is a chain map that sends the basis injectively into the basis, so it preserves the decomposition $\partial x=\partial^+x-\partial^-x$ into disjoint positive parts (\lk{proposition.A.8.2}{Proposition\nobreakspace A.8.2\null }).
The terms of an atom are obtained from its top term by iterating $\partial^-$ and $\partial^+$, so the atom $\langle v\rangle$ goes to $\langle\delta^{\mathrm{St}}_{I,\underline\epsilon}(v)\rangle$.
\end{proof}

The faces of the geometric cube are products of zooms of the line into its two rays.

\begin{construction}[Face families of the geometric cube]
\label{con:gnerve-cube-face-families}
\emph{The ray zooms.}
Let $\chi_+\colon\R\to\R$ be the increasing PL embedding with image $(0,\infty)$ that is the identity on $[1,\infty)$, takes the value $2^{-m}$ at $1-m$ for every integer $m\geq0$, and is linear between these points.
Put $\chi_-(x)=-\chi_+(-x)$ for $x\in\R$.
Both are admissible charts of $c_1^1=\GlobeR{1}{1}$, with component pullback the trivially stratified line $\GlobeR{0}{1}$ (\lk{definition.18.3.1}{Definition\nobreakspace 18.3.1\null }, \lk{proposition.13.7.4}{Proposition\nobreakspace 13.7.4\null }).
For $\epsilon\in\{-,+\}$, the \emph{ray zoom} of sign~$\epsilon$ is the zoom along $\chi_\epsilon$ with the median parameter,
\[
  H_\epsilon=Z(\chi_\epsilon,\Med_{\chi_\epsilon})\colon\GlobeR{0}{1}\longrightarrow\GlobeR{1}{1}
\]
(\lk{definition.18.4.4}{Definition\nobreakspace 18.4.4\null }, \lk{construction.18.3.5}{Construction\nobreakspace 18.3.5\null }, \lk{lemma.18.3.6}{Lemma\nobreakspace 18.3.6\null }).

\emph{The face families.}
Let $n\geq0$, let $A\in\mathrm{GL}^{>0}(\FlagR{n},\R^n)$, and let $I=\{i_1<\cdots<i_m\}\subseteq\{1,\ldots,n\}$ and $\underline\epsilon\colon I^c\to\{-,+\}$ be as in \lk{section*.2984}{Notation\nobreakspace 25.6.9\null \nobreakspace\textup{{\textup  {(2)}}\null }}.
Write $\pi_I(z)=(z_{i_1},\ldots,z_{i_m})$, and put
\[
  F_I=(\pi_IA)^{-1}(c_1^m),
  \qquad
  W_{I,\underline\epsilon}=A^{-1}\bigl(V_1\times_{\DSt{1}}\cdots\times_{\DSt{1}}V_n\bigr),
  \qquad
  V_q=\left\{\begin{equations*}[l'l][t]
    c_1^1\times\DSt{1}, & q\in I,\\
    H_{\underline\epsilon(q)}, & q\notin I,
  \end{equations*}\right.
\]
where $V_q$ is the family in coordinate~$z_q$.
For $1\leq a\leq n$ and $\epsilon\in\{-,+\}$, write $W_{a,\epsilon}$ for the partition $W_{I,\underline\epsilon}$ with $I^c=\{n+1-a\}$ and $\underline\epsilon(n+1-a)=\epsilon$.
\end{construction}

\begin{lemma}[The face families are inert]
\label{lem:gnerve-cube-face-families}
In the setting of \lk{construction.25.6.11}{Construction\nobreakspace 25.6.11\null }, write $\pi_IA=(A_I\mid C)$ with $A_I=A[I;\,1,\ldots,m]$.
\begin{enumerate}[label=\textup{(\roman*)}]
  \item\ilb{item:gnerve-cube-face-families-shear}
  The matrix $A_I$ is flag-positive, and the PL flag homeomorphism
  \[
    g_I\colon\R^n\longrightarrow\R^n,
    \qquad
    g_I(x)=\bigl(x_{\leq m}+A_I^{-1}Cx_{>m},\,x_{>m}\bigr),
  \]
  satisfies $\pi_IAg_I^{-1}=(A_I\mid0)$.
  Hence $g_I(F_I)=Q^{\mathrm{geo}}_m(A_I)\times\R^{n-m}$.
  \item\ilb{item:gnerve-cube-face-families-inert}
  The partition $W_{I,\underline\epsilon}$ is an escape family over~$\DSt{1}$ with fibres $F_I$ over~$e_0$ and $Q^{\mathrm{geo}}_n(A)$ over~$e_1$, and it represents an inert morphism $F_I\inertto Q^{\mathrm{geo}}_n(A)$ of $\PastR[+]{n}$.
\end{enumerate}
\end{lemma}
\begin{proof}[prf:gnerve-cube-face-families]
\emph{Assertion~\lk{section*.2991}{\textup{{\textup  {(i)}}\null }}.}
Every initial-column minor of $A_I$ is an initial-column minor of~$A$, hence positive, so $A_I$ is flag-positive (\lk{proposition.24.2.17}{Proposition\nobreakspace 24.2.17\null }).
In particular it is invertible.
The map $g_I$ is upper unitriangular, hence a PL flag homeomorphism (\lk{definition.13.2.3}{Definition\nobreakspace 13.2.3\null }), and
\[
  (A_I\mid0)\,g_I(x)=A_Ix_{\leq m}+Cx_{>m}=\pi_IAx
  \qquad(x\in\R^n).
\]
Therefore $g_I$ carries $F_I=(\pi_IA)^{-1}(c_1^m)$ to $(A_I\mid0)^{-1}(c_1^m)=Q^{\mathrm{geo}}_m(A_I)\times\R^{n-m}$.

\emph{Assertion~\lk{section*.2992}{\textup{{\textup  {(ii)}}\null }}.}
\emph{Step~1: the families $V_q$ are alternating.}
In dimension one, alternating and tame escape families over~$\DSt{1}$ agree (\lk{lemma.24.2.28}{Lemma\nobreakspace 24.2.28\null }).
Every escape family over~$\DSt{1}$ is flagged-stratified, so it has a row chart at every point of every row (\lk{corollary.13.4.44}{Corollary\nobreakspace 13.4.44\null }).
In dimension one every row chart has slopes at most~$0$ (\lk{definition.24.1.12}{Definition\nobreakspace 24.1.12\null }).
Indeed, if its spatial dimension is~$1$, then the left-hand side of the slope inequality is the norm on~$\R^0$, and if its spatial dimension is~$0$, then every leaf has at most one point (\lk{definition.24.1.11}{Definition\nobreakspace 24.1.11\null }).
The fibres of $c_1^1\times\DSt{1}$ and of $H_\pm$ are partitions of the line by at most one point, so they are finite polyhedral (\lk{definition.24.1.2}{Definition\nobreakspace 24.1.2\null }).
Hence all $V_q$ are tame (\lk{notation.24.1.13}{Notation\nobreakspace 24.1.13\null }).

\emph{Step~2: $W_{I,\underline\epsilon}$ is an escape family from $F_I$ to $Q^{\mathrm{geo}}_n(A)$.}
The product of the $V_q$ is alternating (\lk{section*.2747}{Proposition\nobreakspace 24.2.27\null \nobreakspace\textup{{\textup  {(i)}}\null }}), so its preimage under~$A$ is an escape family (\lk{section*.2734}{Theorem\nobreakspace 24.2.16\null \nobreakspace\textup{{\textup  {(ii)}}\null }}).
Products commute with restriction to the vertices (\lk{section*.2748}{Proposition\nobreakspace 24.2.27\null \nobreakspace\textup{{\textup  {(ii)}}\null }}).
Over~$e_1$ every factor is~$c_1^1$, so the fibre is $A^{-1}(c_1^n)=Q^{\mathrm{geo}}_n(A)$.
Over~$e_0$ the factors with $q\notin I$ are trivially stratified lines, so the fibre is~$F_I$.

\emph{Step~3: $W_{I,\underline\epsilon}$ is inert.}
Let $K\subseteq\R^n$ be compact.
For $q\notin I$, the zoom parameter $\Med_{\chi_{\underline\epsilon(q)}}$ agrees for all sufficiently small times with $\chi_{\underline\epsilon(q)}$ on the projection of~$AK$ to coordinate~$q$ (\lk{section*.2265}{Definition\nobreakspace 18.3.2\null \nobreakspace\textup{{\textup  {(1)}}\null }}), and $\chi_{\underline\epsilon(q)}$ takes values in a ray of~$c_1^1$.
So there is $\tau\in(0,1]$ such that over $K\times\{T_1\leq\tau\}$ the coordinates $z_q$ with $q\notin I$ impose no condition.
There $W_{I,\underline\epsilon}$ is the product of $F_I|_K$ with the row partition of $\{T_1\leq\tau\}$.
Hence $W_{I,\underline\epsilon}$ is locally $T_1$-constant near~$\{e_0\}$ (\lk{definition.19.5.2}{Definition\nobreakspace 19.5.2\null }), and it is inert by \lk{lemma.19.5.4}{Lemma\nobreakspace 19.5.4\null } and \lk{theorem.19.6.1}{Theorem\nobreakspace 19.6.1\null }.
\end{proof}

\begin{definition}[Geometric face maps]
\label{def:gnerve-geometric-cube-faces}
In the setting of \lk{lemma.25.6.12}{Lemma\nobreakspace 25.6.12\null }, let
\[
  r_I\colon\rho_n\mol F_I\xrightarrow{\;\simeq\;}P_m(A_I)
\]
be the equivalence given by transport along the shear~$g_I$ (\lk{section*.2991}{Lemma\nobreakspace 25.6.12\null \nobreakspace\textup{{\textup  {(i)}}\null }}, \lk{corollary.18.4.7}{Corollary\nobreakspace 18.4.7\null }) and removal of the $n-m$ identity coordinates (\lk{section*.2926}{Proposition\nobreakspace 25.2.7\null \nobreakspace\textup{{\textup  {(i)}}\null }}, \lk{section*.878}{Proposition\nobreakspace 8.2.36\null \nobreakspace\textup{{\textup  {(ii)}}\null }}).
The \emph{geometric face map} of $(I,\underline\epsilon)$ is the functor
\[
  \delta^{\mathrm{geo}}_{I,\underline\epsilon}=\rho_n\mol(W_{I,\underline\epsilon})\circ r_I^{-1}\colon P_m(A_I)\longrightarrow P_n(A)
\]
(\lk{section*.2992}{Lemma\nobreakspace 25.6.12\null \nobreakspace\textup{{\textup  {(ii)}}\null }}).
For $1\leq a\leq n$ and $\epsilon\in\{-,+\}$, put $A_{\hat a}=A[\{1,\ldots,n\}\setminus\{n+1-a\};\,1,\ldots,n-1]$, and write $\delta^{\mathrm{geo}}_{a,\epsilon}\colon P_{n-1}(A_{\hat a})\to P_n(A)$ for the face map with $I^c=\{n+1-a\}$ and $\underline\epsilon(n+1-a)=\epsilon$.
\end{definition}

\begin{lemma}[Geometric face maps insert endpoints]
\label{lem:gnerve-geometric-faces-insert}
The geometric face map $\delta^{\mathrm{geo}}_{I,\underline\epsilon}\colon P_m(A_I)\inertto P_n(A)$ of \lk{definition.25.6.13}{Definition\nobreakspace 25.6.13\null } is inert.
For every word~$v$ of length~$m$ it sends $g_v$ to $g_w$, where $w=\delta^{\mathrm{St}}_{I,\underline\epsilon}(v)$ (\lk{notation.25.6.9}{Notation\nobreakspace 25.6.9\null }).
\end{lemma}
\begin{proof}[prf:gnerve-geometric-faces-insert]
The map is inert because $W_{I,\underline\epsilon}$ is (\lk{section*.2992}{Lemma\nobreakspace 25.6.12\null \nobreakspace\textup{{\textup  {(ii)}}\null }}).

\emph{Step~1: the source.}
Transport along~$g_I$ acts on strata by the homeomorphism~$g_I$ (\lk{section*.2486}{Proposition\nobreakspace 20.5.5\null \nobreakspace\textup{{\textup  {(iii)}}\null }}), and removal of identity coordinates acts by the projection to the first $m$ coordinates (\lk{section*.2496}{Lemma\nobreakspace 20.6.5\null \nobreakspace\textup{{\textup  {(ii)}}\null }}).
Since $\pi_IAg_I^{-1}=(A_I\mid0)$, both preserve the signs of the coordinates $z_q$ with $q\in I$.
So $r_I^{-1}$ sends $g_v$ to the generator of the stratum of~$F_I$ on which these signs are prescribed by~$v$.

\emph{Step~2: a constant section.}
Let $z\in\R^n$ be the point with $z_q\in\{-1,0,1\}$ of the sign prescribed by~$v$ for $q\in I$, and with $z_q=\pm1$ of sign $\underline\epsilon(q)$ for $q\notin I$.
Then $A^{-1}z$ lies in the stratum of~$F_I$ found in Step~1.
Since $\chi_\epsilon$ fixes the point~$\pm1$ of sign~$\epsilon$, its median parameter fixes this point at all times (\lk{lemma.18.3.6}{Lemma\nobreakspace 18.3.6\null }).
So at every time $t\in\DSt{1}$, the coordinate $z_q$ lies on the point stratum of the fibre $V_q|_t$ if and only if $q\in I$ and $z_q=0$.
Hence the stratum of $W_{I,\underline\epsilon}|_t$ that contains $A^{-1}z$ has the same dimension for all~$t$.
The constant section $t\mapsto A^{-1}z$ is therefore an exit section of constant relative dimension (\lk{construction.20.4.2}{Construction\nobreakspace 20.4.2\null }), so it is cocartesian (\lk{section*.2479}{Theorem\nobreakspace 20.4.25\null \nobreakspace\textup{{\textup  {(ii)}}\null }}).

\emph{Step~3: the target.}
At $t=1$ the point $A^{-1}z$ lies in $E_w$ with $w=\delta^{\mathrm{St}}_{I,\underline\epsilon}(v)$.
The cocartesian section computes the action of $W_{I,\underline\epsilon}$ on the components of the strata (\lk{section*.2488}{Corollary\nobreakspace 20.5.6\null \nobreakspace\textup{{\textup  {(i)}}\null }}), and therefore on generators (\lk{corollary.20.6.13}{Corollary\nobreakspace 20.6.13\null }).
\end{proof}

Two general facts compute the signed faces of the cube: they are zooms into the ends of a compact diagram, and the top term of their marks is the sum of their generators.

\begin{lemma}[Signed faces are zooms into the ends]
\label{lem:gnerve-end-zoom}
Let $n\geq1$, let $Y\in\Past(\FlagR{n})$ have end radius $R_0>0$ (\lk{definition.13.6.2}{Definition\nobreakspace 13.6.2\null }), let $0\leq j<n$ and $\epsilon\in\{-,+\}$, and let $M>R_0+5$.
Put
\[
  B^\circ=\bigl\{y\in\R^n:\ \abs{y_i}<M-1\ \text{for }i\neq j+1,\quad R_0+\tfrac32<\epsilon y_{j+1}<M-1\bigr\}.
\]
\begin{enumerate}[label=\textup{(\roman*)}]
  \item\ilb{item:gnerve-end-zoom-codimension}
  No stratum of~$Y$ of codimension greater than~$j$ meets $\{\epsilon y_{j+1}>R_0\}$.
  \item\ilb{item:gnerve-end-zoom-face}
  The inert inclusion $\partial_j^\epsilon(\mol Y)\inertto\mol Y$ (\lk{definition.3.1.10}{Definition\nobreakspace 3.1.10\null }) is represented by a zoom along an admissible chart of~$Y$ with image~$B^\circ$.
  Under \lk{corollary.20.6.13}{Corollary\nobreakspace 20.6.13\null }, its map on $j$-generators is the map $\Str_j(Y)\cap B^\circ\to\Str_j(Y)$ given by inclusion.
\end{enumerate}
\end{lemma}
\begin{proof}[prf:gnerve-end-zoom]
\emph{Assertion~\lk{section*.2995}{\textup{{\textup  {(i)}}\null }}.}
A stratum of codimension $c>j$ lies in $[-R_0,R_0]^c\times\R^{n-c}$ (\lk{section*.2054}{Proposition\nobreakspace 16.4.1\null \nobreakspace\textup{{\textup  {(ii)}}\null }}), so $\abs{y_{j+1}}\leq R_0$ on it.

\emph{Assertion~\lk{section*.2996}{\textup{{\textup  {(ii)}}\null }}.}
\emph{Step~1: the cut.}
Put $c=\epsilon(R_0+2)$.
The slab $\{\abs{y_{j+1}-c}<1\}$ lies in the end $\{\epsilon y_{j+1}>R_0\}$, where $Y$ is invariant under translation in~$y_{j+1}$.
So $(c,1)$ is a strong transverse cut of~$Y$ in direction~$y_{j+1}$ (\lk{definition.19.8.1}{Definition\nobreakspace 19.8.1\null }).
Since $M>\max\{R_0,\abs{c}+1\}+2$, its boxes $B_-$, $B_+$ and $D_M$ are defined (\lk{construction.19.8.2}{Construction\nobreakspace 19.8.2\null }) and collared in~$Y$ (\lk{lemma.19.8.3}{Lemma\nobreakspace 19.8.3\null }), and $B^\circ$ is the interior of~$B_\epsilon$.
Write $Y_\pm$ for the half-space diagrams of the cut (\lk{definition.19.8.5}{Definition\nobreakspace 19.8.5\null }).
The cut exhibits
\[
  \mol Y\simeq\mol Y_+\circ_j\mol Y_-,
\]
and the factor inclusions are the box zooms $Y_\pm\inertto Y$ (\lk{section*.2402}{Lemma\nobreakspace 19.8.9\null \nobreakspace\textup{{\textup  {(i)}}\null }}).
The zoom $Y_\epsilon\inertto Y$ is represented by a zoom along an admissible chart with image~$B^\circ$ (\lk{lemma.19.8.4}{Lemma\nobreakspace 19.8.4\null }, \lk{lemma.19.5.8}{Lemma\nobreakspace 19.5.8\null }).

\emph{Step~2: the outer factor is the signed face.}
By~\lk{section*.2995}{\textup{{\textup  {(i)}}\null }} no stratum of codimension greater than~$j$ meets~$B^\circ$.
Hence $\mol Y_\epsilon$ has no generators above degree~$j$ (\lk{section*.2485}{Proposition\nobreakspace 20.5.5\null \nobreakspace\textup{{\textup  {(ii)}}\null }}, \lk{corollary.20.6.13}{Corollary\nobreakspace 20.6.13\null }), so it is an iterated identity extension of a $j$-molecule (\lk{proposition.3.2.5}{Proposition\nobreakspace 3.2.5\null }), and its $j$-face of sign~$\epsilon$ is included by the identity (\lk{section*.309}{Lemma\nobreakspace 3.4.1\null \nobreakspace\textup{{\textup  {(i)}}\null }}).
The $j$-face of sign~$\epsilon$ of the composite is the $j$-face of sign~$\epsilon$ of its factor $\mol Y_\epsilon$, followed by the factor inclusion (\lk{section*.313}{Lemma\nobreakspace 3.4.1\null \nobreakspace\textup{{\textup  {(iii)}}\null }\nobreakspace\textup{{\textup  {(b)}}\null }}).
So the inclusion of $\partial_j^\epsilon(\mol Y)$ is represented by the zoom $Y_\epsilon\inertto Y$.
A zoom along a chart acts on strata by the chart (\lk{section*.2485}{Proposition\nobreakspace 20.5.5\null \nobreakspace\textup{{\textup  {(ii)}}\null }}), which gives the map on generators.
\end{proof}

\begin{lemma}[The top term of a mark]
\label{lem:gnerve-top-terms}
Let $K$ be an augmented directed complex with a loop-free unital basis (\lk{proposition.A.8.2}{Proposition\nobreakspace A.8.2\null }) whose nerve $\nu K$ is gaunt.
For a $j$-cell~$x$ of $\nu K$, write $x_j\in K_j$ for its top term $x_j^-=x_j^+$ (\lk{proposition.4.3.24}{Proposition\nobreakspace 4.3.24\null }).
For every $j\geq0$, every $j$-molecule $(D,s)\in\Mol_j$ and every functor $f\colon D\to\nu K$,
\[
  (fs)_j=\sum_{t\in\Gen_j(D)}\bigl(f\gamma_D(t)\bigr)_j .
\]
\end{lemma}
\begin{proof}[prf:gnerve-top-terms]
For $j=0$ the molecule is a point, with the mark as its only generator (\lk{lemma.3.1.18}{Lemma\nobreakspace 3.1.18\null }).

Let $j\geq1$, and let $b$ be a basis element of~$K_j$.
For a $j$-cell~$x$ of $\nu K$, let $\deg_b(x)\in\N$ be the coefficient of~$b$ in~$x_j$.
The top term of an identity is~$0$, and $(z\circ_iy)_j=z_j+y_j$ for all $0\leq i<j$ \cite[{Definitions~2.6 and~2.8}]{Ste04}.
Hence $\deg_b$ defines a functor from the gaunt category $(\nu K)_{\leq j}$ to $\Bdeloop{j}\N$ (\lk{lemma.2.3.12}{Lemma\nobreakspace 2.3.12\null }, \lk{theorem.A.3.10}{Theorem\nobreakspace A.3.10\null }).
Its composite with~$f$ is the functor $D\to\Bdeloop{j}\N$ of weight $t\mapsto\deg_b(f\gamma_D(t))$ (\lk{lemma.2.4.14}{Lemma\nobreakspace 2.4.14\null }), so
\[
  \deg_b(fs)=\sum_{t\in\Gen_j(D)}\deg_b\bigl(f\gamma_D(t)\bigr)
\]
by \lk{lemma.3.4.3}{Lemma\nobreakspace 3.4.3\null }.
This holds for every~$b$, which proves the formula.
\end{proof}

\begin{proposition}[Geometric Gray cubes agree with Steiner's cubes]
\label{prop:gnerve-gray-cubes-steiner}
Let $n\geq0$ and $A\in\mathrm{GL}^{>0}(\FlagR{n},\R^n)$ (\lk{definition.24.2.3}{Definition\nobreakspace 24.2.3\null }), and use \lk{notation.25.6.9}{Notation\nobreakspace 25.6.9\null }.
Write $e^{\otimes n}$ for the word of degree~$n$.
\begin{enumerate}[label=\textup{(\roman*)}]
  \item\ilb{item:gnerve-gray-cubes-steiner-atomic-faces}
  For every $0\leq j<n$ and every $\epsilon\in\{-,+\}$, the inert inclusion of the signed face $\partial_j^\epsilon(P_n(A),p_n(A))$ into $P_n(A)$ (\lk{definition.3.1.10}{Definition\nobreakspace 3.1.10\null }) induces a bijection from the $j$-generators of this face to the generators~$g_w$ whose words~$w$ support $\langle e^{\otimes n}\rangle_j^\epsilon$ in~$Q[n]$ (\lk{proposition.A.8.1}{Proposition\nobreakspace A.8.1\null }, \lk{proposition.A.8.4}{Proposition\nobreakspace A.8.4\null }).
  Each of these words has coefficient~$1$ in $\langle e^{\otimes n}\rangle_j^\epsilon$.
  \item\ilb{item:gnerve-gray-cubes-steiner-equivalence}
  There is a unique equivalence
  \[
    \theta_{n,A}\colon P_n(A)\xrightarrow{\;\simeq\;}c_1^{\otimes^{\mathrm{Cam}}n}\cong\nu Q[n].
  \]
  It sends $g_w$ to $\langle w\rangle$ for every word~$w$ of length~$n$.
  For every $I\subseteq\{1,\ldots,n\}$ with $m$ elements and every $\underline\epsilon\colon I^c\to\{-,+\}$, the square
  \[
    \dg{207}{121.77905pt}{33.40407pt}{32.53743pt}
  \]
  commutes (\lk{definition.25.6.13}{Definition\nobreakspace 25.6.13\null }).
  In particular, $\theta_{n,A}\circ\delta^{\mathrm{geo}}_{a,\epsilon}\simeq\delta^{\mathrm{St}}_{a,\epsilon}\circ\theta_{n-1,A_{\hat a}}$ for all $1\leq a\leq n$ and $\epsilon\in\{-,+\}$.
\end{enumerate}
\end{proposition}
\begin{proof}[prf:gnerve-gray-cubes-steiner]
We prove both assertions by induction on~$n$, for all~$A$.
For $n=0$ both categories are~$c_0$, with the empty word as their only generator (\lk{proposition.16.1.12}{Proposition\nobreakspace 16.1.12\null }, \lk{lemma.25.3.4}{Lemma\nobreakspace 25.3.4\null }).
Let $n\geq1$, and write $(P,p)=(P_n(A),p_n(A))$ and $Q=Q^{\mathrm{geo}}_n(A)$.
All spaces of cells of the gaunt category $\nu Q[n]$ are discrete (\lk{corollary.4.4.7}{Corollary\nobreakspace 4.4.7\null }, \lk{theorem.A.3.10}{Theorem\nobreakspace A.3.10\null }), so functors from a free category to $\nu Q[n]$ form a discrete space, and two of them agree if they agree on generators (\lk{lemma.2.6.16}{Lemma\nobreakspace 2.6.16\null }).

\emph{Step~1: there is an equivalence $f\colon P_{\leq n-1}\xrightarrow{\simeq}(\nu Q[n])_{\leq n-1}$ with $f(g_w)=\langle w\rangle$ for every word~$w$ of degree less than~$n$.}
We construct equivalences $f_k\colon P_{\leq k}\to(\nu Q[n])_{\leq k}$ of free categories with this property by induction on $k<n$.
The generators on both sides are indexed by the words (\lk{lemma.25.6.10}{Lemma\nobreakspace 25.6.10\null }), which gives $f_0$.

Let $1\leq k<n$, and let $w$ be a word of degree~$k$.
Let $I$ be the set of the $k$ coordinates $n+1-a$ with $w_a=e$, and let $\underline\epsilon$ be the signs of the other letters, so that $w=\delta^{\mathrm{St}}_{I,\underline\epsilon}(e^{\otimes k})$.
The generators $g_w$ and $\langle w\rangle$ are the images of the top generators $g_{e^{\otimes k}}$ and $\langle e^{\otimes k}\rangle$ under $\delta^{\mathrm{geo}}_{I,\underline\epsilon}$ and $\delta^{\mathrm{St}}_{I,\underline\epsilon}$ (\lk{lemma.25.6.14}{Lemma\nobreakspace 25.6.14\null }, \lk{section*.2989}{Lemma\nobreakspace 25.6.10\null \nobreakspace\textup{{\textup  {(iii)}}\null }}).
The two functors
\[
  f_{k-1}\circ(\delta^{\mathrm{geo}}_{I,\underline\epsilon})_{\leq k-1},\quad
  (\delta^{\mathrm{St}}_{I,\underline\epsilon}\circ\theta_{k,A_I})_{\leq k-1}
  \colon\ P_k(A_I)_{\leq k-1}\longrightarrow(\nu Q[n])_{\leq k-1}
\]
agree on generators by the same two results and the induction hypothesis for~$k$, so they agree.
Evaluating them on the attaching sphere of $g_{e^{\otimes k}}$ shows that $f_{k-1}$ carries the attaching sphere of~$g_w$ to that of~$\langle w\rangle$.
Since this holds for every word of degree~$k$, the equivalence $f_{k-1}$ and the bijection $g_w\mapsto\langle w\rangle$ define the required~$f_k$ (\lk{definition.2.1.2}{Definition\nobreakspace 2.1.2\null }, \lk{corollary.2.4.1}{Corollary\nobreakspace 2.4.1\null }, \lk{lemma.2.6.1}{Lemma\nobreakspace 2.6.1\null }).
Put $f=f_{n-1}$.

\emph{Step~2: the signed faces of~$Q$.}
Fix $0\leq j<n$ and $\epsilon\in\{-,+\}$.
The strata of~$Q$ are finite polyhedral, so there is a PL flag homeomorphism~$\varphi$ such that $Y:=\varphi(Q)$ is a compact pasting diagram (\lk{lemma.25.6.6}{Lemma\nobreakspace 25.6.6\null }, \lk{theorem.24.1.8}{Theorem\nobreakspace 24.1.8\null }, \lk{definition.13.6.3}{Definition\nobreakspace 13.6.3\null }).
Transport along~$\varphi$ is an equivalence of molecules $(P,p)\simeq\mol Y$ that acts on strata by~$\varphi$ (\lk{corollary.18.4.7}{Corollary\nobreakspace 18.4.7\null }, \lk{section*.2486}{Proposition\nobreakspace 20.5.5\null \nobreakspace\textup{{\textup  {(iii)}}\null }}).
Let $R_0$ be an end radius of~$Y$, let $U=\{\epsilon y_{j+1}>R_0\}$, and let $B^\circ\subseteq U$ be the open box of \lk{lemma.25.6.15}{Lemma\nobreakspace 25.6.15\null }.
By \lk{section*.2996}{Lemma\nobreakspace 25.6.15\null \nobreakspace\textup{{\textup  {(ii)}}\null }}, we have to find the components of $\Str_j(Y)\cap B^\circ$ and the strata of~$Y$ that contain them.

For a subset $J\subseteq\{1,\ldots,n\}$ with $j$ elements, put $G_J=\varphi\{x\in\R^n:(Ax)_J=0\}$.
The minor $\det A[J;\,1,\ldots,j]$ is positive, so the equations $(Ax)_J=0$ determine $x_{\leq j}$ as a function of~$x_{>j}$.
Since $\varphi$ is triangular (\lk{definition.13.2.3}{Definition\nobreakspace 13.2.3\null }), $G_J$ is the graph of a function of~$y_{>j}$.
By \lk{section*.2995}{Lemma\nobreakspace 25.6.15\null \nobreakspace\textup{{\textup  {(i)}}\null }} no further coordinate of $Ax$ vanishes on $G_J\cap U$.
This set is connected, as a graph over a half-space, so it lies in $\varphi(E_{w(J)})$ for a single word~$w(J)$ of degree~$j$, with $e$ in the slots $n+1-q$ for $q\in J$.
Moreover $\abs{y_i}\leq R_0$ on it for all $i\leq j$ (\lk{section*.2054}{Proposition\nobreakspace 16.4.1\null \nobreakspace\textup{{\textup  {(ii)}}\null }}), so $G_J\cap B^\circ$ is the graph over the projection of~$B^\circ$ to the coordinates~$y_{>j}$.
Hence $\Str_j(Y)\cap B^\circ$ has one component $G_J\cap B^\circ$ for every~$J$, and this component lies in the stratum of~$w(J)$.

It remains to compute the signs in~$w(J)$.
For $R>R_0$ let $x(R)$ be the point of $\varphi^{-1}(G_J)$ for which $y=\varphi(x(R))$ satisfies $y_{j+1}=\epsilon R$ and $y_i=0$ for all $i>j+1$.
Since $\varphi^{-1}$ is triangular and increasing in every coordinate, the coordinates $x_i(R)$ with $i>j+1$ do not depend on~$R$, and $\epsilon x_{j+1}(R)\to+\infty$ as $R\to+\infty$.
By \lk{lemma.25.6.7}{Lemma\nobreakspace 25.6.7\null }, for every $q\notin J$ and all sufficiently large~$R$,
\[
  \operatorname{sgn}\bigl((Ax(R))_q\bigr)
  =\epsilon\,(-1)^{\#\{q'\in J:\,q'>q\}}
  =\epsilon\,(-1)^{\#\{a'<a:\,w(J)_{a'}=e\}}
  \qquad(a=n+1-q).
\]
So $w(J)$ is the word with $e$ in the slots given by~$J$ and with the endpoint of sign $\epsilon(-1)^{r}$ in every other slot, where $r$ is the number of letters~$e$ before this slot.
By the formula for the atoms of a tensor product, $\langle e^{\otimes n}\rangle_j^\epsilon$ is the sum of these words over all~$J$, each with coefficient~$1$, because $\langle e\rangle_1=e$, $\langle e\rangle_0^-=0$ and $\langle e\rangle_0^+=1$ (\lk{proposition.A.8.1}{Proposition\nobreakspace A.8.1\null }).
This proves~\lk{section*.2999}{\textup{{\textup  {(i)}}\null }}.

\emph{Step~3: $f$ carries $p\sigma_{n-1}^\epsilon$ to the face $d_{n-1}^\epsilon\langle e^{\otimes n}\rangle$ for both signs~$\epsilon$.}
Let $0\leq j<n$ and $\eta\in\{-,+\}$.
The $j$-cell $p\sigma_j^\eta$ is the mark of $\partial_j^\eta(P,p)$ followed by the inclusion of this face.
By \lk{lemma.25.6.16}{Lemma\nobreakspace 25.6.16\null }, Step~2 and Step~1, its image has top term
\[
  \bigl(f(p\sigma_j^\eta)\bigr)_j=\langle e^{\otimes n}\rangle_j^\eta .
\]
For $j<n-1$ we have $\sigma_{n-1}^\epsilon\sigma_j^\eta=\sigma_j^\eta$ (\lk{section*.63}{Proposition\nobreakspace 1.1.28\null \nobreakspace\textup{{\textup  {(iii)}}\null }\nobreakspace\textup{{\textup  {(a)}}\null }}), so $\langle e^{\otimes n}\rangle_j^\eta$ is also the term of degree~$j$ and sign~$\eta$ of $f(p\sigma_{n-1}^\epsilon)$.
For $j=n-1$ and $\eta=\epsilon$, the formula gives the top term of $f(p\sigma_{n-1}^\epsilon)$.
These are the terms of $d_{n-1}^\epsilon\langle e^{\otimes n}\rangle$, and a cell of $\nu Q[n]$ is determined by its terms (\lk{proposition.4.3.24}{Proposition\nobreakspace 4.3.24\null }).

\emph{Step~4: the equivalence~$\theta_{n,A}$.}
The category $P$ is an atom with mark~$p$ (\lk{lemma.25.6.8}{Lemma\nobreakspace 25.6.8\null }), so it is obtained from $P_{\leq n-1}$ by attaching~$p$ along the cells $p\sigma_{n-1}^\pm$ (\lk{definition.3.3.1}{Definition\nobreakspace 3.3.1\null }).
Likewise $\nu Q[n]$ is obtained from $(\nu Q[n])_{\leq n-1}$ by attaching $\langle e^{\otimes n}\rangle$ along $d_{n-1}^\pm\langle e^{\otimes n}\rangle$ (\lk{corollary.4.4.7}{Corollary\nobreakspace 4.4.7\null }, \lk{section*.2988}{Lemma\nobreakspace 25.6.10\null \nobreakspace\textup{{\textup  {(ii)}}\null }}).
By Step~3, $f$ therefore extends to an equivalence $\theta_{n,A}\colon P\to\nu Q[n]$ with $\theta_{n,A}(p)=\langle e^{\otimes n}\rangle$, and it sends $g_w$ to~$\langle w\rangle$ for every word~$w$.
It is the only equivalence, because a gaunt atom has a contractible automorphism space (\lk{corollary.6.3.6}{Corollary\nobreakspace 6.3.6\null }).
The two composites in each square send $g_v$ to the atom of $\delta^{\mathrm{St}}_{I,\underline\epsilon}(v)$ (\lk{lemma.25.6.14}{Lemma\nobreakspace 25.6.14\null }, \lk{section*.2989}{Lemma\nobreakspace 25.6.10\null \nobreakspace\textup{{\textup  {(iii)}}\null }}), so they agree.
This proves~\lk{section*.3000}{\textup{{\textup  {(ii)}}\null }}.
\end{proof}

The codimension-one faces are tensor products of a vertex of the interval with identities.

\begin{notation}[Vertex insertions]
\label{not:gbridge-vertex-insertions}
For $r\geq0$, write $C_r=c_1^{\otimes^{\mathrm{geo}}r}\in\Mol_\omega^+$, with $C_0=c_0$, and write $T_r$ for the $r$-fold geometric tensor product of $\Mol_\omega^+$ (\lk{construction.24.5.7}{Construction\nobreakspace 24.5.7\null }, \lk{proposition.25.2.7}{Proposition\nobreakspace 25.2.7\null }).
Let $n\geq1$, $1\leq a\leq n$ and $\epsilon\in\{-,+\}$.
\begin{enumerate}[label=\textup{(\arabic*)}]
  \item\ilb{item:gbridge-vertex-insertions-vertices}
  Let $\kappa\colon c_0\xrightarrow{\simeq}S_1(\GlobeR{0}{1})$ be the equivalence of the stabilization colimit for $\GlobeR{0}{1}=\GlobeR{0}{0}\times\R$ (\lk{notation.24.5.4}{Notation\nobreakspace 24.5.4\null }), and identify $S_1(\GlobeR{1}{1})$ with~$c_1$ (\lk{proposition.16.1.12}{Proposition\nobreakspace 16.1.12\null }).
  Put
  \[
    v_\epsilon=S_1(H_\epsilon)\circ\kappa\colon c_0\longrightarrow c_1,
  \]
  where $H_\epsilon\colon\GlobeR{0}{1}\inertto\GlobeR{1}{1}$ is the ray zoom of \lk{construction.25.6.11}{Construction\nobreakspace 25.6.11\null }.
  \item\ilb{item:gbridge-vertex-insertions-insertions}
  Let $\lambda_a\colon C_{n-1}\xrightarrow{\simeq}T_n(c_1,\ldots,c_0,\ldots,c_1)$ be the equivalence built from unitors and associators that inserts the unit in slot~$a$, and put
  \[
    v_{a,\epsilon}=T_n(\id_{c_1},\ldots,v_\epsilon,\ldots,\id_{c_1})\circ\lambda_a\colon C_{n-1}\longrightarrow C_n .
  \]
  \item\ilb{item:gbridge-vertex-insertions-span}
  Let $A\in\mathrm{GL}^{>0}(\FlagR{n},\R^n)$.
  Write $m_n$ for the functor presented by the span
  \[
    (\PastR[+]{1})^n
    \xleftarrow[\simeq]{\;(\Phi_{\id})^n\;}
    (\Past_{\mathrm{alt}}^+(\R^1))^n
    \xrightarrow{\;\otimes\;}
    \Past_{\mathrm{alt}}^+(\R^n)
    \xrightarrow{\;\Phi_A\;}
    \PastR[+]{n}
  \]
  of \lk{proposition.24.5.2}{Proposition\nobreakspace 24.5.2\null } and \lk{proposition.24.2.27}{Proposition\nobreakspace 24.2.27\null }.
\end{enumerate}
\end{notation}

\begin{lemma}[The geometric cube faces are geometric tensor products of endpoint inclusions]
\label{lem:gbridge-geometric-tensor-faces}
Let $n\geq1$, $1\leq a\leq n$, $\epsilon\in\{-,+\}$ and $A\in\mathrm{GL}^{>0}(\FlagR{n},\R^n)$ (\lk{definition.24.2.3}{Definition\nobreakspace 24.2.3\null }), and put $I=\{1,\ldots,n\}\setminus\{n+1-a\}$.
Let $W_{a,\epsilon}\colon F_I\inertto Q^{\mathrm{geo}}_n(A)$ be the face family of \lk{construction.25.6.11}{Construction\nobreakspace 25.6.11\null } and \lk{section*.2992}{Lemma\nobreakspace 25.6.12\null \nobreakspace\textup{{\textup  {(ii)}}\null }}, and use \lk{notation.25.6.18}{Notation\nobreakspace 25.6.18\null }.
\begin{enumerate}[label=\textup{(\roman*)}]
  \item\ilb{item:gbridge-geometric-tensor-faces-vertices}
    The morphism $v_-\colon c_0\to c_1$ is the source vertex of~$c_1$, and $v_+$ is its target vertex.
  \item\ilb{item:gbridge-geometric-tensor-faces-unstable}
    There are equivalences
    \[
      \sigma\colon m_n(c_1^1,\ldots,\GlobeR{0}{1},\ldots,c_1^1)\xrightarrow{\;\simeq\;}F_I,
      \qquad
      \tau\colon m_n(c_1^1,\ldots,c_1^1)\xrightarrow{\;\simeq\;}Q^{\mathrm{geo}}_n(A),
    \]
    with $\GlobeR{0}{1}$ in slot~$a$, such that in $\PastR[+]{n}$
    \[
      W_{a,\epsilon}\circ\sigma\simeq\tau\circ m_n\bigl(\id_{c_1^1},\ldots,H_\epsilon,\ldots,\id_{c_1^1}\bigr).
    \]
  \item\ilb{item:gbridge-geometric-tensor-faces-stable}
    There are equivalences $\sigma^{\mathrm{st}}\colon C_{n-1}\xrightarrow{\simeq}S_n(F_I)$ and $\tau^{\mathrm{st}}\colon C_n\xrightarrow{\simeq}S_n(Q^{\mathrm{geo}}_n(A))$, the second one being the equivalence of \lk{lemma.25.6.6}{Lemma\nobreakspace 25.6.6\null }, such that in $\Mol_\omega^+$
    \[
      S_n(W_{a,\epsilon})\circ\sigma^{\mathrm{st}}\simeq\tau^{\mathrm{st}}\circ v_{a,\epsilon}.
    \]
\end{enumerate}
\end{lemma}
\begin{proof}[prf:gbridge-geometric-tensor-faces]
\emph{Assertion~\lk{section*.3005}{\textup{{\textup  {(i)}}\null }}.}
Take $n=1$ and $A=(1)$ in \lk{section*.3000}{Proposition\nobreakspace 25.6.17\null \nobreakspace\textup{{\textup  {(ii)}}\null }}.
There $F_\varnothing=\GlobeR{0}{1}$, the shear is the identity, and $W_{1,\epsilon}=H_\epsilon$, so $v_\epsilon$ realizes to the face $\delta^{\mathrm{geo}}_{1,\epsilon}$ (\lk{proposition.25.2.3}{Proposition\nobreakspace 25.2.3\null }).
This face corresponds to~$\delta^{\mathrm{St}}_{1,\epsilon}$, which picks the vertex $0$ for $\epsilon=-$ and $1$ for $\epsilon=+$.
Since $de=1-0$, these are the source and the target of the edge~$e$.
Realization is fully faithful on globes (\lk{section*.776}{Proposition\nobreakspace 7.3.15\null \nobreakspace\textup{{\textup  {(iii)}}\null }}), so the claim holds in~$\Mol_\omega^+$.

\emph{Assertion~\lk{section*.3006}{\textup{{\textup  {(ii)}}\null }}.}
Put $X_a=H_\epsilon$ and $X_i=c_1^1\times\DSt{1}$ for $i\neq a$.
These families are alternating by Step~1 of \lk{section*.2993}{Proof of\space Lemma\nobreakspace 25.6.12\null }, so $(X_1,\ldots,X_n)$ is a morphism of $(\Past_{\mathrm{alt}}^+(\R^1))^n$ from $\mathbf U=(c_1^1,\ldots,\GlobeR{0}{1},\ldots,c_1^1)$ to $\mathbf V=(c_1^1,\ldots,c_1^1)$.
In $X_1\otimes\cdots\otimes X_n=X_n\times_{\DSt{1}}\cdots\times_{\DSt{1}}X_1$ the factor~$X_i$ occupies coordinate $z_{n+1-i}$ (\lk{notation.24.2.26}{Notation\nobreakspace 24.2.26\null }).
Hence
\[
  \Phi_A(X_1\otimes\cdots\otimes X_n)=A^{-1}\bigl(X_n\times_{\DSt{1}}\cdots\times_{\DSt{1}}X_1\bigr)=W_{a,\epsilon}.
\]
The span that presents~$m_n$ gives a natural equivalence
\[
  \eta\colon m_n\circ(\Phi_{\id})^n\xrightarrow{\;\simeq\;}\Phi_A\circ\otimes .
\]
Its naturality square at $(X_1,\ldots,X_n)$ is the claim, with $\sigma=\eta_{\mathbf U}$ and $\tau=\eta_{\mathbf V}$.

\emph{Assertion~\lk{section*.3007}{\textup{{\textup  {(iii)}}\null }}.}
The fixed-frame span of \lk{lemma.24.5.8}{Lemma\nobreakspace 24.5.8\null }, with $n$ stages equal to~$1$, identity input frames and output frame~$A$, gives a natural equivalence
\[
  b\colon T_n\circ(S_1)^n\xrightarrow{\;\simeq\;}S_n\circ m_n .
\]
Let $\boldsymbol\kappa$ be the tuple with $\kappa$ in slot~$a$ and identities in the other slots, and put
\[
  \sigma^{\mathrm{st}}=S_n(\sigma)\circ b_{\mathbf U}\circ T_n(\boldsymbol\kappa)\circ\lambda_a,
  \qquad
  \tau^{\mathrm{st}}=S_n(\tau)\circ b_{\mathbf V}.
\]
The second one is the equivalence of \lk{lemma.25.6.6}{Lemma\nobreakspace 25.6.6\null }, which evaluates the same span at~$\mathbf V$.
By~\lk{section*.3006}{\textup{{\textup  {(ii)}}\null }} and the naturality of~$b$,
\[
  S_n(W_{a,\epsilon})\circ\sigma^{\mathrm{st}}
  \simeq\tau^{\mathrm{st}}\circ T_n\bigl(\id_{c_1},\ldots,S_1(H_\epsilon)\circ\kappa,\ldots,\id_{c_1}\bigr)\circ\lambda_a
  =\tau^{\mathrm{st}}\circ v_{a,\epsilon}. \qedhere
\]
\end{proof}
\begin{lemma}[Geometric cubes are Steiner cubes, with faces]
\label{lem:gbridge-cube-identifications}
Write $F=\Lseg_{\Mol_\omega^+}\circ\yo\colon\Mol_\omega^+\to\Seg(\Theta)$, with its strong monoidal structure for $\otimes^{\mathrm{geo}}$ (\lk{section*.2978}{Theorem\nobreakspace 25.6.4\null \nobreakspace\textup{{\textup  {(ii)}}\null }}) and its unit equivalence $u_0\colon c_0\xrightarrow{\simeq}F(c_0)$.
For $n\geq0$ put $X_n=F(C_n)$ with $C_n=c_1^{\otimes^{\mathrm{geo}}n}$, and write $\mu_{a,c}\colon X_a\otimes^{\mathrm{geo}}X_c\xrightarrow{\simeq}X_{a+c}$ for the structure equivalences.
\begin{enumerate}[label=\textup{(\roman*)}]
  \item\ilb{item:gbridge-cube-identifications-objects}
    There are equivalences $\theta_n\colon X_n\xrightarrow{\simeq}j(Q[n])$, unique up to unique homotopy; in particular $\theta_0=u_0^{-1}$.
    For all $a,c\geq0$ the composite
    \[
      \psi_{a,c}\colon j(Q[a])\otimes^{\mathrm{geo}}j(Q[c])\xrightarrow{\theta_a^{-1}\otimes\theta_c^{-1}}X_a\otimes^{\mathrm{geo}}X_c\xrightarrow{\mu_{a,c}}X_{a+c}\xrightarrow{\theta_{a+c}}j(Q[a+c])
    \]
    is an equivalence, and it is the unique equivalence between these objects up to unique homotopy.
  \item\ilb{item:gbridge-cube-identifications-faces}
    For every $k\geq0$ and $\epsilon\in\{-,+\}$, with $\delta_\epsilon\colon G[0]\to G[1]$ the map of complexes picking the vertex $0$ ($\epsilon=-$) or $1$ ($\epsilon=+$), and $\rho,\ell$ the right and left unitors of $\otimes^{\mathrm{geo}}$,
    \begin{gather*}
      \psi_{k,1}\circ\bigl(\id_{j(Q[k])}\otimes^{\mathrm{geo}}j(\delta_\epsilon)\bigr)\circ\rho^{-1}\simeq j(\id_{Q[k]}\otimes\delta_\epsilon),
      \\
      \psi_{1,k}\circ\bigl(j(\delta_\epsilon)\otimes^{\mathrm{geo}}\id_{j(Q[k])}\bigr)\circ\ell^{-1}\simeq j(\delta_\epsilon\otimes\id_{Q[k]}).
    \end{gather*}
\end{enumerate}
\end{lemma}
\begin{proof}[prf:gbridge-cube-identifications]
\emph{Assertion~\lk{section*.3009}{\textup{{\textup  {(i)}}\null }}.}
For $P\in\Mol_n^+$ there is a natural equivalence
\[
  F(S_nP)\simeq N_\Theta(i_n\rho_nP)
\]
(\lk{section*.2932}{Lemma\nobreakspace 25.2.8\null \nobreakspace\textup{{\textup  {(iv)}}\null }}).
Choose $A\in\mathrm{GL}^{>0}(\FlagR{n},\R^n)$.
Since $C_n\simeq S_n(Q^{\mathrm{geo}}_n(A))$ (\lk{lemma.25.6.6}{Lemma\nobreakspace 25.6.6\null }), the nerve of the equivalence $\theta_{n,A}$ of \lk{section*.3000}{Proposition\nobreakspace 25.6.17\null \nobreakspace\textup{{\textup  {(ii)}}\null }} gives an equivalence $\theta_n\colon X_n\simeq j(Q[n])$.
Uniqueness, and with it independence of~$A$, is \lk{section*.2954}{Lemma\nobreakspace 25.4.9\null \nobreakspace\textup{{\textup  {(ii)}}\null }}.
Since $j(Q[0])=c_0$, the equivalence $u_0^{-1}$ is the case $n=0$.
The composite $\psi_{a,c}$ is an equivalence because its three factors are, and it is unique by \lk{section*.2954}{Lemma\nobreakspace 25.4.9\null \nobreakspace\textup{{\textup  {(ii)}}\null }}.

\emph{Assertion~\lk{section*.3010}{\textup{{\textup  {(ii)}}\null }}.}
\emph{Step~1: for all $1\leq a\leq n$ and all~$\epsilon$, the insertion $v_{a,\epsilon}\colon C_{n-1}\to C_n$ of \lk{notation.25.6.18}{Notation\nobreakspace 25.6.18\null } satisfies}
\[
  \theta_n\circ F(v_{a,\epsilon})\simeq j(\delta^{\mathrm{St}}_{a,\epsilon})\circ\theta_{n-1}.
\]
Put $I=\{1,\ldots,n\}\setminus\{n+1-a\}$, and let $W_{a,\epsilon}\colon F_I\inertto Q^{\mathrm{geo}}_n(A)$ be the face family of \lk{construction.25.6.11}{Construction\nobreakspace 25.6.11\null }.
The equivalences $\theta_{n-1,A_{\hat a}}\circ r_I$ and $\theta_{n,A}$ (\lk{definition.25.6.13}{Definition\nobreakspace 25.6.13\null }) give equivalences
\[
  \bar\theta\colon F(S_nF_I)\simeq j(Q[n-1]),
  \qquad
  \bar\theta'\colon F(S_nQ^{\mathrm{geo}}_n(A))\simeq j(Q[n]),
\]
and the face square of \lk{section*.3000}{Proposition\nobreakspace 25.6.17\null \nobreakspace\textup{{\textup  {(ii)}}\null }} becomes
\[
  \bar\theta'\circ F(S_nW_{a,\epsilon})\simeq j(\delta^{\mathrm{St}}_{a,\epsilon})\circ\bar\theta .
\]
Precompose with $F(\sigma^{\mathrm{st}})$, where $\sigma^{\mathrm{st}}\colon C_{n-1}\simeq S_n(F_I)$ and $\tau^{\mathrm{st}}\colon C_n\simeq S_n(Q^{\mathrm{geo}}_n(A))$ are the equivalences of \lk{section*.3007}{Lemma\nobreakspace 25.6.19\null \nobreakspace\textup{{\textup  {(iii)}}\null }}, with $S_n(W_{a,\epsilon})\circ\sigma^{\mathrm{st}}\simeq\tau^{\mathrm{st}}\circ v_{a,\epsilon}$.
By rigidity, $\bar\theta\circ F(\sigma^{\mathrm{st}})\simeq\theta_{n-1}$ and $\bar\theta'\circ F(\tau^{\mathrm{st}})\simeq\theta_n$ (\lk{section*.2954}{Lemma\nobreakspace 25.4.9\null \nobreakspace\textup{{\textup  {(ii)}}\null }}), which gives the claim.

\emph{Step~2: the right face.}
For $n=1$ Step~1 reads $\theta_1\circ F(v_\epsilon)\circ u_0\simeq j(\delta_\epsilon)$.
Let $n=a=k+1$.
Then $v_{k+1,\epsilon}=(\id_{C_k}\otimes^{\mathrm{geo}}v_\epsilon)\circ\rho^{-1}$, and the naturality of~$\mu$ and the right unit diagram of~$F$ give
\[
  F(v_{k+1,\epsilon})\simeq\mu_{k,1}\circ\bigl(\id_{X_k}\otimes^{\mathrm{geo}}(F(v_\epsilon)\circ u_0)\bigr)\circ\rho^{-1}
  \simeq\mu_{k,1}\circ\bigl(\id_{X_k}\otimes^{\mathrm{geo}}(\theta_1^{-1}\circ j(\delta_\epsilon))\bigr)\circ\rho^{-1}.
\]
Since $\delta^{\mathrm{St}}_{k+1,\epsilon}=\id_{Q[k]}\otimes\delta_\epsilon$, Step~1 and the naturality of~$\rho$ yield
\begin{align*}
  j(\id_{Q[k]}\otimes\delta_\epsilon)
  &\simeq\theta_{k+1}\circ F(v_{k+1,\epsilon})\circ\theta_k^{-1}\\
  &\simeq\theta_{k+1}\circ\mu_{k,1}\circ(\theta_k^{-1}\otimes^{\mathrm{geo}}\theta_1^{-1})\circ\bigl(\id_{j(Q[k])}\otimes^{\mathrm{geo}}j(\delta_\epsilon)\bigr)\circ\rho^{-1},
\end{align*}
which is the first formula.

\emph{Step~3: the left face.}
For $a=1$ we have $v_{1,\epsilon}=(v_\epsilon\otimes^{\mathrm{geo}}\id_{C_k})\circ\ell^{-1}$ and $\delta^{\mathrm{St}}_{1,\epsilon}=\delta_\epsilon\otimes\id_{Q[k]}$.
The computation of Step~2, with the left unit diagram of~$F$ and the naturality of~$\ell$, gives the second formula.
\end{proof}

\begin{lemma}[Geometric cylinders on all cube maps are the strict cylinders]
\label{lem:gbridge-cylinder-naturality}
Use $\psi$ of \lk{section*.3009}{Lemma\nobreakspace 25.6.20\null \nobreakspace\textup{{\textup  {(i)}}\null }}.
For every map $h\colon Q[m]\to Q[n]$ in $\square_{\mathrm{St}}$,
\[
  \psi_{n,1}\circ\bigl(j(h)\otimes^{\mathrm{geo}}\id_{j(Q[1])}\bigr)\circ\psi_{m,1}^{-1}\simeq j(h\otimes\id_{G[1]}),
  \qquad
  \psi_{1,n}\circ\bigl(\id_{j(Q[1])}\otimes^{\mathrm{geo}}j(h)\bigr)\circ\psi_{1,m}^{-1}\simeq j(\id_{G[1]}\otimes h).
\]
\end{lemma}
\begin{proof}[prf:gbridge-cylinder-naturality]
We prove the first formula and indicate the changes for the second one at the end.
For $h\colon Q[m]\to Q[n]$ put
\[
  T(h):=\psi_{n,1}\circ\bigl(j(h)\otimes^{\mathrm{geo}}\id_{j(Q[1])}\bigr)\circ\psi_{m,1}^{-1}\colon j(Q[m+1])\to j(Q[n+1]).
\]
By \lk{section*.2953}{Lemma\nobreakspace 25.4.9\null \nobreakspace\textup{{\textup  {(i)}}\null }}, $T(h)\simeq j(H)$ for a unique map $H\colon Q[m]\otimes G[1]\to Q[n]\otimes G[1]$, and it suffices to show $H=h\otimes\id_{G[1]}$.
The basis of $Q[m]\otimes G[1]$ consists of $y\otimes0$, $y\otimes1$ and $y\otimes e$ for $y$ in the basis $\{0,1,e\}^m$ of $Q[m]$ (\lk{proposition.A.8.4}{Proposition\nobreakspace A.8.4\null }); a map of complexes is determined by its values on a basis.

\emph{Endpoint faces $y\otimes\epsilon$.}
By \lk{section*.3010}{Lemma\nobreakspace 25.6.20\null \nobreakspace\textup{{\textup  {(ii)}}\null }} for $k=m$ and $k=n$, naturality of $\otimes^{\mathrm{geo}}$ and of the unitor $\rho$,
\begin{equations*}
  T(h)\circ j(\id\otimes\delta_\epsilon)
  &\simeq& \psi_{n,1}\circ\bigl(j(h)\otimes\id\bigr)\circ\bigl(\id\otimes j(\delta_\epsilon)\bigr)\circ\rho^{-1}
  \;\simeq\; \psi_{n,1}\circ\bigl(\id\otimes j(\delta_\epsilon)\bigr)\circ\bigl(j(h)\otimes\id_{c_0}\bigr)\circ\rho^{-1}\\
  &\simeq& \psi_{n,1}\circ\bigl(\id\otimes j(\delta_\epsilon)\bigr)\circ\rho^{-1}\circ j(h)
  \;\simeq\; j(\id\otimes\delta_\epsilon)\circ j(h).
\end{equations*}
By faithfulness of $j$, $H\circ(\id\otimes\delta_\epsilon)=(h\otimes\id)\circ(\id\otimes\delta_\epsilon)$, so $H(y\otimes\epsilon)=h(y)\otimes\epsilon$ for every basis element $y$.

\emph{Cylinders $y\otimes e$.}
We show $H(y\otimes e)=h(y)\otimes e$ by induction on the degree $d$ of $y$.
By the endpoint faces and the induction hypothesis applied to the terms of $\partial y$,
\[
  \partial H(y\otimes e)=H\bigl(\partial y\otimes e+(-1)^dy\otimes(1-0)\bigr)=\partial\bigl(h(y)\otimes e\bigr).
\]
Write the positive chain $H(y\otimes e)$ as $a_0\otimes0+a_1\otimes1+z\otimes e$ with $a_0,a_1\in Q[n]_{d+1}^*$ and $z\in Q[n]_d^*$ (\lk{proposition.A.8.1}{Proposition\nobreakspace A.8.1\null }).
The augmentation $\epsilon_1\colon G[1]\to G[0]$ sending $0,1$ to the unit and $e$ to $0$ is a map of complexes.
Applying $\id_{Q[n]}\otimes\epsilon_1$ to the displayed equation gives $\partial(a_0+a_1)=0$, so $a_0+a_1=0$ by \lk{lemma.25.4.1}{Lemma\nobreakspace 25.4.1\null }, the basis of $Q[n]$ being loop-free and unital (\lk{proposition.A.8.4}{Proposition\nobreakspace A.8.4\null }), and hence $a_0=a_1=0$.
Comparing the coefficients of $-\otimes1$ in $\partial(z\otimes e)=\partial(h(y)\otimes e)$ now gives $z=h(y)$.
Thus $H$ and $h\otimes\id_{G[1]}$ agree on the basis.

\emph{The second formula.}
The argument is the same for $\id_{G[1]}\otimes h$, with the left faces of \lk{section*.3010}{Lemma\nobreakspace 25.6.20\null \nobreakspace\textup{{\textup  {(ii)}}\null }} and the collapse of the first tensor factor.
Here $\partial(e\otimes y)=(1-0)\otimes y-e\otimes\partial y$, and the last step compares the coefficients of $1\otimes-$.
\end{proof}

\begin{proposition}[The full Gray cube category is strong monoidal for the geometric product]
\label{prop:gbridge-cubes-strong-monoidal}
The functor $j\colon(\square_{\mathrm{St}},\otimes,G[0])\to(\Seg(\Theta),\otimes^{\mathrm{geo}},c_0)$ of \lk{definition.25.4.8}{Definition\nobreakspace 25.4.8\null } admits a strong monoidal structure whose structure equivalences are
\begin{gather*}
  \psi_{K,L}:=j(u_{K\otimes L})^{-1}\circ\psi_{a,c}\circ\bigl(j(u_K)\otimes^{\mathrm{geo}}j(u_L)\bigr)\colon j(K)\otimes^{\mathrm{geo}}j(L)\xrightarrow{\simeq}j(K\otimes L)
  \\
  (a=\dim K,\ c=\dim L),
\end{gather*}
with $\psi_{a,c}$ of \lk{section*.3009}{Lemma\nobreakspace 25.6.20\null \nobreakspace\textup{{\textup  {(i)}}\null }} and $u$ the unique isomorphisms onto the cubes $Q[n]$ of \lk{section*.2954}{Lemma\nobreakspace 25.4.9\null \nobreakspace\textup{{\textup  {(ii)}}\null }}.
Equivalently (\lk{section*.2955}{Lemma\nobreakspace 25.4.9\null \nobreakspace\textup{{\textup  {(iii)}}\null }}), Campion's canonical functor $\square\to\Cat_\omega^{\mathrm{inc}}\simeq\Seg(\Theta)$ is strong monoidal from the strict Gray product to $\otimes^{\mathrm{geo}}$.
\end{proposition}
\begin{proof}[prf:gbridge-cubes-strong-monoidal]
\emph{Step~0: transport to all objects.}
Every object of $\square_{\mathrm{St}}$ is a complex isomorphic to some $Q[n]$, and the isomorphism $u_K\colon K\cong Q[\dim K]$ is unique (\lk{section*.2954}{Lemma\nobreakspace 25.4.9\null \nobreakspace\textup{{\textup  {(ii)}}\null }}); in particular $u_{Q[n]}=\id$, and $c_{a,c}:=u_{Q[a]\otimes Q[c]}$ is the canonical isomorphism $Q[a]\otimes Q[c]\cong Q[a+c]$, so the map to $j(Q[a]\otimes Q[c])$ is $j(c_{a,c})^{-1}\circ\psi_{a,c}$.
By uniqueness, $u_{K\otimes L}=c_{a,c}\circ(u_K\otimes u_L)$, so $\psi_{K,L}$ is well defined and for maps $f\colon K\to K'$, $g\colon L\to L'$ the naturality square of $\psi$ at $(f,g)$ is conjugate, by the isomorphisms $j(u)$, to its square at $(u_{K'}fu_K^{-1},u_{L'}gu_L^{-1})$.
So it suffices to treat maps between the cubes $Q[n]$ themselves, with $f\otimes g$ read through $c$; and every coherence axiom for $(K,L,M)$ is conjugate to the one for $(Q[\dim K],Q[\dim L],Q[\dim M])$.

\emph{Step~1: the image of $j$ is a monoidal $1$-category.}
Let $\mathcal C\subseteq\Seg(\Theta)$ be the replete full subcategory on the objects $j(Q[n])$.
It contains the unit $c_0=j(Q[0])$ and is closed under $\otimes^{\mathrm{geo}}$ by \lk{section*.3009}{Lemma\nobreakspace 25.6.20\null \nobreakspace\textup{{\textup  {(i)}}\null }}, so it is a monoidal full subcategory (\lk{proposition.A.7.6}{Proposition\nobreakspace A.7.6\null }).
Its mapping spaces are discrete (\lk{section*.2953}{Lemma\nobreakspace 25.4.9\null \nobreakspace\textup{{\textup  {(i)}}\null }}), so $\mathcal C$ is equivalent to its homotopy category.
The tensor product, the associator and the unitors descend to an ordinary monoidal structure on this $1$-category.
A strong monoidal structure on $j\colon\square_{\mathrm{St}}\to\mathcal C$ is then classical data: natural isomorphisms $\psi_{K,L}$ and a unit isomorphism satisfying the associativity and unit axioms.

\emph{Step~2: coherence is automatic.}
Each associativity axiom compares two isomorphisms $(j(Q[a])\otimes j(Q[b]))\otimes j(Q[c])\to j(Q[a+b+c])$, and each unit axiom two isomorphisms into $j(Q[a])$; they agree by \lk{section*.2954}{Lemma\nobreakspace 25.4.9\null \nobreakspace\textup{{\textup  {(ii)}}\null }}.
The same rigidity shows that $\psi_{a,0}$ and $\psi_{0,a}$ are the unitors.
So it remains to prove naturality:
\[
  N(f,g)\colon\quad \psi_{a',c'}\circ\bigl(j(f)\otimes^{\mathrm{geo}}j(g)\bigr)\simeq j(f\otimes g)\circ\psi_{a,c}
  \qquad(f\colon Q[a]\to Q[a'],\ g\colon Q[c]\to Q[c']),
\]
where $j(f\otimes g)$ stands for $j(c_{a',c'}\circ(f\otimes g)\circ c_{a,c}^{-1})$.

\emph{Step~3: reduction to one side.}
In $\square_{\mathrm{St}}$, $f\otimes g=(f\otimes\id_{Q[c']})\circ(\id_{Q[a]}\otimes g)$, and $j(f)\otimes j(g)\simeq(j(f)\otimes\id)\circ(\id\otimes j(g))$ by bifunctoriality; so $N(f,\id_{Q[c']})$ and $N(\id_{Q[a]},g)$ imply $N(f,g)$.

\emph{Step~4: reduction to the arrow.}
We show $N(f,\id_{Q[c]})$ by induction on $c$.
For $c=0$ it is naturality of the right unitor, since $\psi_{a,0}$ is the unitor.
For $c\geq1$, write $Q[c]=Q[c-1]\otimes G[1]$; then $f\otimes\id_{Q[c]}=(f\otimes\id_{Q[c-1]})\otimes\id_{G[1]}$ in $\square_{\mathrm{St}}$.
Using the associator $\alpha$ of $\otimes^{\mathrm{geo}}$ and $\psi_{c-1,1}$, the map $j(f)\otimes\id_{j(Q[c])}$ is conjugate to $(j(f)\otimes\id_{j(Q[c-1])})\otimes\id_{j(Q[1])}$.
By the induction hypothesis $N(f,\id_{Q[c-1]})$ and by \lk{lemma.25.6.21}{Lemma\nobreakspace 25.6.21\null } applied to $f\otimes\id_{Q[c-1]}$, this is in turn conjugate, through $\psi_{a+c-1,1}\circ(\psi_{a,c-1}\otimes\id)$, to $j(f\otimes\id_{Q[c]})$.
The total conjugating isomorphism
\[
  \psi_{a+c-1,1}\circ(\psi_{a,c-1}\otimes\id)\circ\alpha^{-1}\circ(\id\otimes\psi_{c-1,1}^{-1})\colon j(Q[a])\otimes j(Q[c])\xrightarrow{\simeq}j(Q[a+c])
\]
is homotopic to $\psi_{a,c}$ by \lk{section*.2954}{Lemma\nobreakspace 25.4.9\null \nobreakspace\textup{{\textup  {(ii)}}\null }}, and likewise on the target side, which gives $N(f,\id_{Q[c]})$.
The same induction on $a$ with the second formula of \lk{lemma.25.6.21}{Lemma\nobreakspace 25.6.21\null } gives $N(\id_{Q[a]},g)$.
\end{proof}

To obtain compatibility of the further localizations with the flagged Gray product, we use the right cylinder quotient (\lk{lemma.4.3.12}{Lemma\nobreakspace 4.3.12\null }) for right tensoring and pass to left tensoring by odd duality (\lk{lemma.4.3.9}{Lemma\nobreakspace 4.3.9\null }).
All suspensions, cylinders, and dualities below are taken in $\Seg(\Theta)$, where their properties rest solely on the flagged product of \lk{section*.3093}{Proposition\nobreakspace A.3.23\null \nobreakspace\textup{{\textup  {(iv)}}\null }} and not on its localizations.

\begin{notation}[Tails of suspended terminal maps]
\label{not:gbridge-suspension-tails}
In $\Seg(\Theta)$ write $\otimes$ for the flagged product $\otimes^{\mathrm{Cam}}$ (\lk{section*.3093}{Proposition\nobreakspace A.3.23\null \nobreakspace\textup{{\textup  {(iv)}}\null }}) and $\Sigma$ for $\Sigma_{\Seg}$ (\lk{section*.373}{Lemma\nobreakspace 4.3.7\null \nobreakspace\textup{{\textup  {(i)}}\null }}).
For $D\in\Seg(\Theta)$, let $t_D\colon D\to c_0$ be the terminal map.
For $0\leq r\leq\omega$, the \emph{tail} of~$t_D$ from~$r$ is the set $\{\Sigma^kt_D\mid r\leq k<\omega\}$, and $W_r(D)$ is the class of morphisms that the localization of $\Seg(\Theta)$ at this tail inverts.
\end{notation}

\begin{lemma}[Tails are stable under right tensoring]
\label{lem:gbridge-right-terminal-maps}
Let $D\in\Seg(\Theta)$, and use \lk{notation.25.6.23}{Notation\nobreakspace 25.6.23\null }.
\begin{enumerate}[label=\textup{(\roman*)}]
  \item\ilb{item:gbridge-right-terminal-maps-shift}
  For every finite~$r$, $\Sigma W_r(D)\subseteq W_{r+1}(D)$.
  \item\ilb{item:gbridge-right-terminal-maps-tensor}
  For every $0\leq r\leq\omega$, every $f\in W_r(D)$ and every $X\in\Seg(\Theta)$, $f\otimes X\in W_r(D)$.
\end{enumerate}
\end{lemma}
\begin{proof}[prf:gbridge-right-terminal-maps]
The class $W_r(D)$ is the strongly saturated class generated by the tail of~$t_D$ from~$r$ (\cite[{Theorem~9.5.7.1, \href{https://kerodon.net/tag/06VH}{Tag\nobreakspace 06VH}}]{Lur18}, \cite[{Proposition~9.6.9.23, \href{https://kerodon.net/tag/06XQ}{Tag\nobreakspace 06XQ}}]{Lur18}, \cite[{Corollary~9.6.9.25, \href{https://kerodon.net/tag/06XS}{Tag\nobreakspace 06XS}}]{Lur18}).
In particular it is closed under composition, pushouts, retracts and colimits of arrows, and $W_k(D)\subseteq W_r(D)$ for $k\geq r$.

\emph{Assertion~\lk{section*.3014}{\textup{{\textup  {(i)}}\null }}.}
Compose the bipointed suspension with the localization at $W_{r+1}(D)$ under~$\partial c_1$.
The composite preserves colimits and inverts the generators $\Sigma^kt_D$ ($k\geq r$) of $W_r(D)$, so it inverts $W_r(D)$.

\emph{Assertion~\lk{section*.3015}{\textup{{\textup  {(ii)}}\null }}.}
\emph{Step~1: $(\Sigma^kt_D)\otimes c_1\in W_k(D)$ for every finite~$k$.}
For $k=0$, naturality of the flagged right cylinder quotient (\lk{lemma.4.3.12}{Lemma\nobreakspace 4.3.12\null }) factors $t_D\otimes c_1$ as
\[
  D\otimes c_1\longrightarrow\Sigma D\xrightarrow{\;\Sigma t_D\;}\Sigma c_0=c_1 .
\]
The first map is a pushout of $D\otimes\partial c_1\to\partial c_1$, which is a coproduct of two copies of~$t_D$.
The second map is a generator of $W_0(D)$.
So both maps lie in $W_0(D)$.

Let $k\geq0$, and assume the claim for $g=\Sigma^kt_D$.
By the flagged right five-term decomposition (\lk{lemma.4.3.10}{Lemma\nobreakspace 4.3.10\null }), $\Sigma g\otimes c_1$ is a colimit of the arrows
\[
  c_1\vee\Sigma g,
  \qquad
  \Sigma g\vee c_1,
  \qquad
  \Sigma(g\otimes\partial c_1),
  \qquad
  \Sigma(g\otimes c_1)
\]
and of identities.
The first three are colimits of copies of $\Sigma g=\Sigma^{k+1}t_D$ and of identities, so they lie in $W_{k+1}(D)$.
The last one lies in $W_{k+1}(D)$ by the assumption and~\lk{section*.3014}{\textup{{\textup  {(i)}}\null }}.
Hence $\Sigma g\otimes c_1\in W_{k+1}(D)$.

\emph{Step~2: all right factors.}
By Step~1 the colimit-preserving functor $-\otimes c_1$ carries the generators of $W_r(D)$ into $W_r(D)$, so it preserves $W_r(D)$.
By iteration $-\otimes c_1^{\otimes n}$ preserves $W_r(D)$ for every $n\geq0$.
Every $a\in\Theta$ is a retract of a cube \cite[{Corollary~2.4}]{Cam22}, so $-\otimes a$ preserves $W_r(D)$.
Every $X\in\Seg(\Theta)$ is a colimit of objects of~$\Theta$, and $\otimes$ preserves colimits in each variable, so $-\otimes X$ preserves $W_r(D)$.
\end{proof}

\begin{definition}[Walking coinductive equivalences]
\label{def:gbridge-walking-coinductive}
A \emph{walking coinductive equivalence} is a strict $\omega$-category~$J$ together with a factorization $c_1\to J\to c_0$ of the terminal map of~$c_1$ into a folk cofibration and a folk trivial fibration (\cite[{Paragraph~1.6}]{AL20}, \cite[{Definition~4.21}]{HL23}).
\end{definition}

The choice of the factorization does not matter.

\begin{lemma}[All walking coinductive equivalences give the same tails]
\label{lem:gbridge-coinductive-test-choice}
Let $J$ and~$K$ be walking coinductive equivalences (\lk{definition.25.6.25}{Definition\nobreakspace 25.6.25\null }), and let $N\colon\StrCat_\omega\to\Seg(\Theta)$ be the discrete nerve (\lk{section*.3092}{Proposition\nobreakspace A.3.23\null \nobreakspace\textup{{\textup  {(iii)}}\null }}).
Then $W_r(NJ)=W_r(NK)$ for every $0\leq r\leq\omega$ (\lk{notation.25.6.23}{Notation\nobreakspace 25.6.23\null }).
\end{lemma}
\begin{proof}[prf:gbridge-coinductive-test-choice]
By symmetry and \lk{section*.3014}{Lemma\nobreakspace 25.6.24\null \nobreakspace\textup{{\textup  {(i)}}\null }}, it suffices to show $t_{NK}\in W_0(NJ)$.
Indeed this gives $\Sigma^kt_{NK}\in W_k(NJ)\subseteq W_r(NJ)$ for every finite $k\geq r$.
Write $\otimes^{\mathrm{str}}$ for the strict Gray product of strict $\omega$-categories.

\emph{Step~1: a strict homotopy.}
Let $s_0,s_1\colon c_0\to J$ be the endpoints of the arrow of~$J$, and let $s\colon c_0\to K$ be an endpoint of the arrow of~$K$.
The inclusions $\partial c_1\to J$ and $\varnothing\to K$ are folk cofibrations, so their pushout product
\[
  K\amalg K\longrightarrow J\otimes^{\mathrm{str}}K
\]
is a folk cofibration \cite[{Theorem~3.9}]{AL20}.
Lifting against the trivial fibration $K\to c_0$ gives a strict functor $h\colon J\otimes^{\mathrm{str}}K\to K$ that restricts to $\id_K$ along~$s_0$ and to $s\,t_K$ along~$s_1$.

\emph{Step~2: its nerve.}
For all strict $\omega$-categories $A$ and~$B$ there is a map
\[
  NA\otimes NB\longrightarrow N(A\otimes^{\mathrm{str}}B),
\]
natural in $A$ and~$B$, which is the unitor for $A=c_0$.
To construct it, write $NA$ and $NB$ as colimits of the objects $a,b\in\Theta$ over $A$ and~$B$, and use on each pair the map $a\otimes b=N(a\otimes^{\mathrm{str}}b)\to N(A\otimes^{\mathrm{str}}B)$ (\lk{section*.3093}{Proposition\nobreakspace A.3.23\null \nobreakspace\textup{{\textup  {(iv)}}\null }}).
Composing it with $N(h)$ for $A=J$ and $B=K$ gives a map
\[
  H\colon NJ\otimes NK\longrightarrow NK
\]
that restricts to $\id_{NK}$ along $N(s_0)\otimes NK$ and to $N(s\,t_K)$ along $N(s_1)\otimes NK$.

\emph{Step~3: conclusion.}
The map $t_{NJ}\otimes NK$ lies in $W_0(NJ)$ (\lk{section*.3015}{Lemma\nobreakspace 25.6.24\null \nobreakspace\textup{{\textup  {(ii)}}\null }}), and $N(s_0)\otimes NK$ and $N(s_1)\otimes NK$ are sections of it.
After localization at $W_0(NJ)$ these two sections are therefore homotopic, and so are $\id_{NK}$ and $N(s\,t_K)=N(s)\circ t_{NK}$.
Since $t_{NK}\circ N(s)=\id_{c_0}$, the map $t_{NK}$ becomes an equivalence.
\end{proof}

\begin{lemma}[Campion's localizations are localizations at tails]
\label{lem:gbridge-localizations-tails}
Let $n\leq\omega$, let $\underline d$ be a weakly decreasing multi-level on~$[n]$, and let $R,C\leq\omega$ (\cite[{Definition~1.17}]{Cam23b}, \cite[{Definition~1.27}]{Cam23b}, \cite[{Definition~1.33}]{Cam23b}).
Let $I$ be the walking isomorphism and $J$ a walking coinductive equivalence (\lk{definition.25.6.25}{Definition\nobreakspace 25.6.25\null }).
Then $\Cat_{\underline d}^{\mathrm{inc}<R}$ is the localization of $\Seg(\Theta)$ at the union of the following tails (\lk{notation.25.6.23}{Notation\nobreakspace 25.6.23\null }):
\begin{enumerate}[label=\textup{(\arabic*)}]
  \item\ilb{item:gbridge-localizations-tails-dimension}
  the tail of $t_{c_1}$ from~$n$;
  \item\ilb{item:gbridge-localizations-tails-level}
  for every finite $m\leq n$ with finite level $d(m)$, the tail of $t_{S^{d(m)+1}}$ from~$m$, where the sphere is regarded as a space in $\Seg(\Theta)$ and $S^{-1}=\varnothing$;
  \item\ilb{item:gbridge-localizations-tails-rezk}
  the tail of $t_{NI}$ from~$R$.
\end{enumerate}
For $\Cat_{\underline d}^{\mathrm{inc}<^{\mathrm{coind}}C}$ the tail~\lk{section*.3020}{\textup{{\textup  {(3)}}\null }} is replaced by the tail of $t_{NJ}$ from~$C$.
\end{lemma}
\begin{proof}[prf:gbridge-localizations-tails]
The tails~\lk{section*.3020}{\textup{{\textup  {(3)}}\null }} are those of the definition.
A map may be tested on an object of $\Cat_n^{\mathrm{inc}}$ before or after applying the reflector to~$\Cat_n^{\mathrm{inc}}$, so all tests can be imposed in $\Seg(\Theta)$.

\emph{Step~1: the dimension.}
Let $n<\omega$.
We show that $Z\in\Seg(\Theta)$ lies in $\Cat_n^{\mathrm{inc}}$ if and only if it is local for the maps $\Sigma^kt_{c_1}\colon c_{k+1}\to c_k$ with $k\geq n$.
The objects of $\Cat_n^{\mathrm{inc}}$ are those of the form $t_n^*Y$ (\lk{lemma.4.3.5}{Lemma\nobreakspace 4.3.5\null }), and strict $n$-truncation sends these maps to identities, so $t_n^*Y$ is local.
Conversely, let $Z$ be local.
The counit $t_n^*j_n^*Z\to Z$ is an equivalence on the globes $c_k$ with $k\leq n$.
By naturality along $c_{k+1}\to c_k$ it is an equivalence on $c_{k+1}$ if it is one on~$c_k$, for every $k\geq n$.
So it is an equivalence on all globes, and by the Segal condition on~$\Theta$.

\emph{Step~2: one level test.}
Let $k$ be finite, let $d\geq-2$ be finite, and let $Z\in\Seg(\Theta)$.
A \emph{$k$-fold hom} of~$Z$ is an object obtained from~$Z$ by $k$ times choosing two objects and taking the hom between them.
By the adjunction between suspension and hom (\lk{section*.373}{Lemma\nobreakspace 4.3.7\null \nobreakspace\textup{{\textup  {(i)}}\null }}), $Z$ is local for $\Sigma^kt_{S^{d+1}}$ if and only if for every $k$-fold hom of~$Z$, with space of objects~$U$, the map
\[
  U\longrightarrow\Map_{\Spa}(S^{d+1},U)
\]
is an equivalence.
This holds if and only if $U$ is $d$-truncated.
Indeed, for $d\geq-1$ the fibres of the evaluation $\Map_{\Spa}(S^{d+1},U)\to U$ at a point of the sphere are the loop spaces $\Omega^{d+1}U$, and for $d=-2$ the target is a point.

\emph{Step~3: the levels.}
Campion's test at a finite $m\leq n$ with finite level is $\Sigma^mt_{S^{d(m)+1}}$.
Let $Z$ be local for these tests and for the dimension tail.
We show that $Z$ is local for $\Sigma^kt_{S^{d(m)+1}}$ for every finite $k\geq m$, so that the tests may be replaced by their tails.
By Step~2 we have to show that the space of objects of every $k$-fold hom of~$Z$ is $d(m)$-truncated.
If $k\leq n$, then it is $d(k)$-truncated by the test at~$k$, and $d(k)\leq d(m)$.
If $k>n$, then the $n$-fold homs of~$Z$ are spaces by Step~1, and they are $d(m)$-truncated by the first case.
The $k$-fold homs are iterated path spaces of these spaces, so they are $d(m)$-truncated as well.
\end{proof}

\begin{lemma}[The reflected Gray products of Campion]
\label{lem:gbridge-campion-listed-reflections}
Let $n\leq\omega$, let $\underline d$ be a weakly decreasing multi-level on~$[n]$, and let $R,C\leq\omega$.
\begin{enumerate}[label=\textup{(\roman*)}]
  \item\ilb{item:gbridge-cam23b-gray-unique-reflect}
    Writing $L_S\Cat_\omega^{\mathrm{inc}}$ for either of the localizations $\Cat_{\underline d}^{\mathrm{inc}<R}$ and $\Cat_{\underline d}^{\mathrm{inc}<^{\mathrm{coind}}C}$ of $\Seg(\Theta)=\Cat_\omega^{\mathrm{inc}}$, the full subcategory $L_S\Cat_\omega^{\mathrm{inc}}$ is an exponential ideal for $\otimes^{\mathrm{Cam}}$, and its reflector $L_S$ is strong monoidal onto a reflected monoidal biclosed Gray product $\otimes_S$.
    These localizations include $\Cat_n^{\mathrm{inc}}$ and $\Cat_n=\Cat_n^{\mathrm{inc}<0}$ for every $n\leq\omega$.
  \item\ilb{item:gbridge-campion-listed-reflections-unique}
    For every such localization $L_S\Cat_\omega^{\mathrm{inc}}$, the reflected product $\otimes_S$ is the unique monoidal biclosed structure making $\square\to L_S\Cat_\omega^{\mathrm{inc}}$ strong monoidal, and it satisfies the universal property of \lk{section*.3112}{Proposition\nobreakspace A.8.8\null \nobreakspace\textup{{\textup  {(iii)}}\null }}.
\end{enumerate}
\end{lemma}
\begin{proof}[prf:gbridge-campion-listed-reflections]
\emph{Assertion~\lk{section*.3022}{\textup{{\textup  {(i)}}\null }}.}
Let $W$ be the class of morphisms inverted by one of these localizations.
It is the strongly saturated class generated by the union of the tails in \lk{lemma.25.6.27}{Lemma\nobreakspace 25.6.27\null }.

\emph{Step~1: $f\otimes X\in W$ for all $f\in W$ and $X\in\Seg(\Theta)$.}
The colimit-preserving functor $-\otimes X$ carries each of the generating tails into~$W$ (\lk{section*.3015}{Lemma\nobreakspace 25.6.24\null \nobreakspace\textup{{\textup  {(ii)}}\null }}).

\emph{Step~2: odd duality preserves~$W$.}
By the flagged suspension laws (\lk{section*.378}{Lemma\nobreakspace 4.3.9\null \nobreakspace\textup{{\textup  {(ii)}}\null }}), odd duality carries $\Sigma^kt_D$ to $\Sigma^kt_{D'}$, where $D'$ is the odd dual of~$D$ for even~$k$ and the even dual of~$D$ for odd~$k$.
Both dualities fix every space, and they carry $c_1$ and~$I$ to isomorphic categories.
They permute the boundary inclusions of globes up to isomorphism, so they preserve folk cofibrations and folk trivial fibrations, and they carry~$J$ to a walking coinductive equivalence.
By \lk{lemma.25.6.26}{Lemma\nobreakspace 25.6.26\null }, $\Sigma^kt_{D'}$ lies in~$W$ for every generator $\Sigma^kt_D$.
Since odd duality is an involution that preserves colimits, it maps $W$ onto~$W$.

\emph{Step~3: $X\otimes f\in W$ for all $f\in W$ and $X\in\Seg(\Theta)$.}
Flagged odd duality reverses the tensor factors (\lk{section*.379}{Lemma\nobreakspace 4.3.9\null \nobreakspace\textup{{\textup  {(iii)}}\null }}), so
\[
  X\otimes f\simeq\bigl(f^{\opd{\mathrm{odd}}}\otimes X^{\opd{\mathrm{odd}}}\bigr)^{\opd{\mathrm{odd}}},
\]
and the right-hand side lies in~$W$ by Steps~1 and~2.

\emph{Step~4: conclusion.}
By Steps~1 and~3 the localization is compatible with~$\otimes$, so the reflector is strong monoidal for the reflected product (\lk{proposition.A.7.5}{Proposition\nobreakspace A.7.5\null }).
For a local object~$Z$, both internal homs into~$Z$ are local, because mapping a morphism $f\in W$ into them amounts to mapping $f\otimes X$ or $X\otimes f$ into~$Z$.
Hence the local objects form an exponential ideal, and the reflected product is biclosed.
Taking $d(m)=\omega$ for all $m\leq n$ with $R=\omega$ or $R=0$ recovers $\Cat_n^{\mathrm{inc}}$ and $\Cat_n=\Cat_n^{\mathrm{inc}<0}$ for every $n\leq\omega$.

\emph{Assertion~\lk{section*.3023}{\textup{{\textup  {(ii)}}\null }}.}
This follows from~\lk{section*.3022}{\textup{{\textup  {(i)}}\null }} together with \lk{section*.3111}{Proposition\nobreakspace A.8.8\null \nobreakspace\textup{{\textup  {(ii)}}\null }} and \lk{section*.3112}{Proposition\nobreakspace A.8.8\null \nobreakspace\textup{{\textup  {(iii)}}\null }}.
\end{proof}

\begin{corollary}[The geometric Gray product is Campion's Gray product]
\label{cor:gbridge-geo-is-campion}
\begin{enumerate}[label=\textup{(\roman*)}]
  \item\ilb{item:gbridge-geo-is-campion-flagged}
    The identity of $\Seg(\Theta)\simeq\Seg(\Mol_\omega^+)\simeq\Cat_\omega^{\mathrm{inc}}$ underlies a monoidal equivalence $(\Seg(\Theta),\otimes^{\mathrm{geo}},c_0)\simeq(\Cat_\omega^{\mathrm{inc}},\otimes^{\mathrm{Cam}},\square^0)$; no reversal of factors is involved: both products restrict on cubes to $\nu$ of Steiner's tensor product in the orientation of \lk{proposition.A.8.1}{Proposition\nobreakspace A.8.1\null } (\lk{section*.3093}{Proposition\nobreakspace A.3.23\null \nobreakspace\textup{{\textup  {(iv)}}\null }}, \lk{proposition.25.6.22}{Proposition\nobreakspace 25.6.22\null }).
  \item\ilb{item:gbridge-geo-is-campion-localizations}
    Every localization $L_S$ of \lk{section*.3022}{Lemma\nobreakspace 25.6.28\null \nobreakspace\textup{{\textup  {(i)}}\null }} is compatible with $\otimes^{\mathrm{geo}}$, and the induced product on $L_S\Cat_\omega^{\mathrm{inc}}$ is Campion's $\otimes_S$.
    In particular, univalent completion $\Luniv\colon\Seg(\Theta)\to\Catn{\omega}$ and the truncations $L_n\colon\Seg(\Theta)\to\Seg(\Theta_n)$ and $\Luniv_n\circ L_n\colon\Seg(\Theta)\to\Catn{n}$ are strong monoidal from $\otimes^{\mathrm{geo}}$ to Campion's Gray products on $\Catn{\omega}$, $\Cat_n^{\mathrm{inc}}$ and $\Catn{n}$, and these are the unique monoidal biclosed structures making the canonical functor from $\square$ strong monoidal.
  \item\ilb{item:gbridge-geo-is-campion-universal}
    For every monoidal biclosed cocomplete $\mathcal E$, cocontinuous strong monoidal functors $(\Seg(\Theta),\otimes^{\mathrm{geo}})\to\mathcal E$ are equivalently strong monoidal functors $(\square,\otimes)\to\mathcal E$ whose underlying functor extends cocontinuously, and likewise for each $L_S$.
\end{enumerate}
\end{corollary}
\begin{proof}[prf:gbridge-geo-is-campion]
\emph{Assertion~\lk{section*.3025}{\textup{{\textup  {(i)}}\null }}.}
By \lk{proposition.25.6.22}{Proposition\nobreakspace 25.6.22\null } and \lk{section*.2955}{Lemma\nobreakspace 25.4.9\null \nobreakspace\textup{{\textup  {(iii)}}\null }}, Campion's canonical functor $\square\to\Cat_\omega^{\mathrm{inc}}$ is strong monoidal into $\otimes^{\mathrm{geo}}$, which preserves small colimits separately in each variable (\lk{section*.2978}{Theorem\nobreakspace 25.6.4\null \nobreakspace\textup{{\textup  {(ii)}}\null }}).
By \lk{lemma.25.5.5}{Lemma\nobreakspace 25.5.5\null } applied to $\otimes^{\mathrm{geo}}$, the space of cocontinuous strong monoidal equivalences from $\otimes^{\mathrm{Cam}}$ to $\otimes^{\mathrm{geo}}$ over the identity is contractible.
The inverse of its point is the claimed equivalence.

\emph{Assertion~\lk{section*.3026}{\textup{{\textup  {(ii)}}\null }}.}
Compatibility of $L_S$ with a monoidal structure means that $L_S$-equivalences are stable under $X\otimes-$ and $-\otimes X$ (\lk{proposition.A.7.5}{Proposition\nobreakspace A.7.5\null }).
This property depends only on the underlying bifunctor.
It holds for $\otimes^{\mathrm{Cam}}$ by \lk{lemma.25.6.28}{Lemma\nobreakspace 25.6.28\null }, hence for $\otimes^{\mathrm{geo}}$ by~\lk{section*.3025}{\textup{{\textup  {(i)}}\null }}, and the induced monoidal structures on $L_S\Cat_\omega^{\mathrm{inc}}$ agree (\lk{proposition.A.7.7}{Proposition\nobreakspace A.7.7\null }).

The reflector onto $\Cat_n^{\mathrm{inc}}\simeq\Seg(\Theta_n)$ is~$L_n$ (\lk{lemma.4.3.5}{Lemma\nobreakspace 4.3.5\null }).
The localization at all suspended Rezk maps is $\Luniv$ for $n=\omega$ and $\Luniv_n\circ L_n$ for finite~$n$ (\lk{section*.365}{Proposition\nobreakspace 4.3.2\null \nobreakspace\textup{{\textup  {(ii)}}\null }}, \lk{section*.366}{Proposition\nobreakspace 4.3.2\null \nobreakspace\textup{{\textup  {(iii)}}\null }}).
The uniqueness clause is \lk{section*.3111}{Proposition\nobreakspace A.8.8\null \nobreakspace\textup{{\textup  {(ii)}}\null }} for these exponential ideals.

\emph{Assertion~\lk{section*.3027}{\textup{{\textup  {(iii)}}\null }}.}
This is \lk{section*.3112}{Proposition\nobreakspace A.8.8\null \nobreakspace\textup{{\textup  {(iii)}}\null }}, for the identity and for the exponential ideals of \lk{lemma.25.6.28}{Lemma\nobreakspace 25.6.28\null }, transported along~\lk{section*.3025}{\textup{{\textup  {(i)}}\null }}.
\end{proof}

\begin{remark}[Site presentation of the flagged product]
\label{rem:gbridge-campion-site}
The site-localization and Day-reflection presentation of $(\Seg(\Theta),\otimes^{\mathrm{Cam}},c_0)$ over a monoidally suitable site $\cT$, incorporating the empty-complex map $\varnothing_{\PSh(\cT)}\to\yo_{\cT}(\varnothing)$ and monic attaching maps $\partial c_m\rightarrowtail A$, is proved in \lk{lemma.A.3.22}{Lemma\nobreakspace A.3.22\null } and applied to finite, unital, strongly loop-free Steiner complexes in \lk{section*.3093}{Proposition\nobreakspace A.3.23\null \nobreakspace\textup{{\textup  {(iv)}}\null }}.
\end{remark}

\section{The Gray-Monoidal Nerve Theorem}\label{sec:gnerve-monoidal-nerve}

Totality of the Gray cubes gives algebraic uniqueness for monoidal structures on $\Mol_\omega^+$ with Segal descent and a monoidal cube embedding (\lk{theorem.25.5.7}{Theorem\nobreakspace 25.5.7\null }).
The direct geometric tensor on $\PastR[+]{\omega}$ gives such a structure through the stable nerve (\lk{construction.24.5.7}{Construction\nobreakspace 24.5.7\null }, \lk{theorem.25.7.2}{Theorem\nobreakspace 25.7.2\null }).
The resulting tensor on $\Mol_\omega^+$ induces Campion's tensors by Day convolution and localization (\lk{section*.3032}{Theorem\nobreakspace 25.7.2\null \nobreakspace\textup{{\textup  {(iii)}}\null }}).
In adapted frames its generator cells and marked supports have the product description of \lk{proposition.25.7.10}{Proposition\nobreakspace 25.7.10\null }.

\begin{lemma}[Stable monoidal realization]
\label{lem:gnerve-stable-realization}
The stable realization $\rho_\omega=\Luniv\Lseg_{\Mol_\omega^+}\yo\colon(\Mol_\omega^+,\otimes^{\mathrm{geo}},c_0)\to(\Catn{\omega},\otimes^{\mathrm{Cam}},c_0)$ of \lk{proposition.25.2.3}{Proposition\nobreakspace 25.2.3\null } is strong monoidal.
For every $n\geq0$, its restriction to $\Mol_n^+$ is $\rho_\omega S_n\simeq i_n\rho_n$.
\end{lemma}
\begin{proof}[prf:gnerve-stable-realization]
By \lk{section*.2978}{Theorem\nobreakspace 25.6.4\null \nobreakspace\textup{{\textup  {(ii)}}\null }}, the functor $\Lseg_{\Mol_\omega^+}\yo$ is strong monoidal for the geometric Day product.
By \lk{section*.3026}{Corollary\nobreakspace 25.6.29\null \nobreakspace\textup{{\textup  {(ii)}}\null }}, its composite with $\Luniv$ is strong monoidal for Campion's tensor on $\Catn{\omega}$.
The finite-stage restriction follows from \lk{proposition.25.2.3}{Proposition\nobreakspace 25.2.3\null }.
\end{proof}

\begin{theorem}[The Gray-Monoidal Nerve Theorem]
\label{thm:gnerve-monoidal-nerve}
The nerve of \lk{proposition.25.2.7}{Proposition\nobreakspace 25.2.7\null } is a monoidal equivalence
\[
  \mol\colon(\PastR[+]{\omega},\otimes^{\mathrm{geo}},\GlobeR{0}{0})
  \xrightarrow{\;\simeq\;}(\Mol_\omega^+,\otimes,c_0),
\]
where $\otimes^{\mathrm{geo}}$ is the direct geometric tensor of \lk{construction.24.5.7}{Construction\nobreakspace 24.5.7\null }.
The tensor on $\Mol_\omega^+$ has the following properties.
\begin{enumerate}[label=\textup{(\roman*)}]
  \item\ilb{item:gnerve-monoidal-nerve-spaces}
  The spaces $\mathcal M_{\mathrm{Gray}}(\Mol_\omega^+)$ and $\mathcal M_{\mathrm{Gray}}^{\mathrm{intr}}(\Mol_\omega^+)$ of \lk{notation.25.5.6}{Notation\nobreakspace 25.5.6\null } are contractible.
  Their base points are, respectively, the transported geometric tensor with its strong monoidal realization~$\rho_\omega$ and the transported geometric tensor alone.
  \item\ilb{item:gnerve-monoidal-nerve-classes}
  The tensor preserves $\Act$, $\Inert$, and $\Atom_\omega$, adds effective dimensions, and restricts to the algebraic Gray tensor of \lk{lemma.4.3.34}{Lemma\nobreakspace 4.3.34\null } on $\PastR{\omega}\simeq\Mol_\omega$.
  \item\ilb{item:gnerve-monoidal-nerve-descent}
  Day convolution descends along $\Lseg_{\Mol_\omega^+}$ to a monoidal structure on $\Seg(\Mol_\omega^+)$ that preserves small colimits separately in each variable.
  Univalent completion $\Seg(\Mol_\omega^+)\to\Catn{\omega}$ and the truncations to $\Catn{n}$ are strong monoidal from it to Campion's Gray products.
\end{enumerate}
\end{theorem}
Under $\Seg(\Mol_\omega^+)\simeq\Seg(\Theta)\simeq\Cat_\omega^{\mathrm{inc}}$, the descended product is Campion's Gray product of flagged $(\infty,\omega)$-categories, and the truncations to $\Seg(\Theta_n)$ are strong monoidal (\lk{corollary.25.6.29}{Corollary\nobreakspace 25.6.29\null }).
\begin{proof}[prf:gnerve-monoidal-nerve]
Transport $\otimes^{\mathrm{geo}}$ along the equivalence $\mol$ of \lk{proposition.25.2.7}{Proposition\nobreakspace 25.2.7\null }, and write $\otimes^{\mathrm{geo}}$ also for the resulting tensor on $\Mol_\omega^+$.
Its unit is $c_0$ (\lk{proposition.16.1.12}{Proposition\nobreakspace 16.1.12\null }), and $\mol$ is a monoidal equivalence.

\emph{Step~1: Segal descent.}
By \lk{section*.2978}{Theorem\nobreakspace 25.6.4\null \nobreakspace\textup{{\textup  {(ii)}}\null }}, the Day convolution of $\otimes^{\mathrm{geo}}$ on $\PSh(\Mol_\omega^+)$ descends along $\Lseg_{\Mol_\omega^+}$ to a monoidal structure $(\Seg(\Mol_\omega^+),\otimes^{\mathrm{geo}},c_0)$ that preserves small colimits separately in each variable.
The functor $\Lseg_{\Mol_\omega^+}\circ\yo$ is strong monoidal for it.

\emph{Step~2: a point of the realization space.}
By \lk{lemma.25.7.1}{Lemma\nobreakspace 25.7.1\null }, $\rho_\omega$ carries a strong monoidal structure
\[
  R^{\mathrm{geo}}_\bullet\colon(\Mol_\omega^+,\otimes^{\mathrm{geo}},c_0)\longrightarrow(\Catn{\omega},\otimes^{\mathrm{Cam}},c_0).
\]
Thus $(\Mol_\omega^+,\otimes^{\mathrm{geo}},c_0,R^{\mathrm{geo}}_\bullet)\in\mathcal M_{\mathrm{Gray}}(\Mol_\omega^+)$.

\emph{Step~3: a point of the intrinsic space.}
Let $\cC_\square^+\subseteq\Mol_\omega^+$ be the full subcategory of the Gray cubes $S_n(\square^n)$ with $n\geq0$.
These cubes are the tensor powers $c_1^{\otimes^{\mathrm{geo}}n}$.
Indeed, let $A\in\mathrm{GL}^{>0}(\FlagR{n},\R^n)$.
The molecule $\mol Q^{\mathrm{geo}}_n(A)$ represents $c_1^{\otimes^{\mathrm{geo}}n}$ (\lk{lemma.25.6.6}{Lemma\nobreakspace 25.6.6\null }), and it is an $n$-atom with underlying category $c_1^{\otimes^{\mathrm{Cam}}n}$ (\lk{lemma.25.6.8}{Lemma\nobreakspace 25.6.8\null }, \lk{section*.3000}{Proposition\nobreakspace 25.6.17\null \nobreakspace\textup{{\textup  {(ii)}}\null }}).
So is $\square^n$ (\lk{corollary.4.4.7}{Corollary\nobreakspace 4.4.7\null }), and the two atoms are equivalent because the mark of an atom is unique (\lk{lemma.3.4.5}{Lemma\nobreakspace 3.4.5\null }).

Hence $\cC_\square^+$ contains the unit and is closed under $\otimes^{\mathrm{geo}}$.
By \lk{section*.2951}{Corollary\nobreakspace 25.4.7\null \nobreakspace\textup{{\textup  {(ii)}}\null }}, $R^{\mathrm{geo}}_\bullet$ restricts to a strong monoidal equivalence from $\cC_\square^+$ to the full subcategory of Gray cubes in $\Catn{\omega}$.
This subcategory is the image of the strong monoidal embedding $\iota_\square\colon(\square,\otimes)\hookrightarrow(\Catn{\omega},\otimes^{\mathrm{Cam}},c_0)$ (\lk{proposition.4.3.13}{Proposition\nobreakspace 4.3.13\null }).
Composing $\iota_\square$ with the inverse of the equivalence and the inclusion of~$\cC_\square^+$ equips the functor $j_\square^+\colon\square\to\Mol_\omega^+$ of \lk{notation.25.5.6}{Notation\nobreakspace 25.5.6\null } with a strong monoidal structure.
With Step~1 this shows that $(\Mol_\omega^+,\otimes^{\mathrm{geo}},c_0)\in\mathcal M_{\mathrm{Gray}}^{\mathrm{intr}}(\Mol_\omega^+)$.

\emph{Step~4: conclusion.}
The realization and intrinsic spaces are empty or contractible (\lk{section*.2967}{Theorem\nobreakspace 25.5.7\null \nobreakspace\textup{{\textup  {(ii)}}\null }}), so Steps~2 and~3 prove~\lk{section*.3030}{\textup{{\textup  {(i)}}\null }}.
Assertion~\lk{section*.3031}{\textup{{\textup  {(ii)}}\null }} is \lk{section*.2966}{Theorem\nobreakspace 25.5.7\null \nobreakspace\textup{{\textup  {(i)}}\null }} for the point of Step~2.
Assertion~\lk{section*.3032}{\textup{{\textup  {(iii)}}\null }} is Step~1 together with \lk{section*.3026}{Corollary\nobreakspace 25.6.29\null \nobreakspace\textup{{\textup  {(ii)}}\null }}.
\end{proof}

The odd and even dualities of $\Catn{\omega}$ reverse the factors of Campion's product.
We lift them to stable molecules, first as functors and then as monoidal equivalences.

\begin{lemma}[Odd and even dualities of stable molecules]
\label{lem:gnerve-stable-dualities}
Let $\dagger$ be the odd or the even duality of $\Catn{\omega}$ (\lk{section*.377}{Lemma\nobreakspace 4.3.9\null \nobreakspace\textup{{\textup  {(i)}}\null }}).
There is a functor $\dagger\colon\Mol_\omega^+\to\Mol_\omega^+$ with an equivalence
\[
  \beta\colon\rho_\omega\circ\dagger\xrightarrow{\;\simeq\;}\dagger\circ\rho_\omega,
\]
and the pair $(\dagger,\beta)$ is unique up to contractible choice.
It has the following properties.
\begin{enumerate}[label=\textup{(\roman*)}]
  \item\ilb{item:gnerve-stable-dualities-stages}
  For every $n\geq0$, $\dagger$ restricts along $S_n\colon\Mol_n^+\hookrightarrow\Mol_\omega^+$ to the reversal of the odd (even) dimensions among $1,\ldots,n$ (\lk{construction.8.5.7}{Construction\nobreakspace 8.5.7\null }).
  \item\ilb{item:gnerve-stable-dualities-classes}
  The functor $\dagger$ preserves active maps, inert maps and stable atoms.
  \item\ilb{item:gnerve-stable-dualities-involution}
  The action of the group~$C_2$ on $\Catn{\omega}$ by~$\dagger$ lifts along $\rho_\omega$ to an action on $\Mol_\omega^+$ by $(\dagger,\beta)$.
\end{enumerate}
\end{lemma}
\begin{proof}[prf:gnerve-stable-dualities]
Work in $\CatInf=\CatInf(\mathcal U_1)$ (\lk{convention.1.1.1}{Convention\nobreakspace 1.1.1\null }).
For $n\geq0$, write $\dagger_n$ for the reversal of the odd (respectively even) dimensions among $1,\ldots,n$ on $\Catn{n}$ (\lk{proposition.4.2.2}{Proposition\nobreakspace 4.2.2\null }) and on $\Mol_n^+$ (\lk{construction.8.5.7}{Construction\nobreakspace 8.5.7\null }), with $\dagger_0=\id$.
Let $S_n\colon\Mol_n^+\hookrightarrow\Mol_\omega^+$ be the structure functors of the sequential colimit $\Mol_\omega^+=\colim_{n\in\N}\Mol_n^+$ along the identity extensions $J_n^{n+1}\colon\Mol_n^+\hookrightarrow\Mol_{n+1}^+$, with transition equivalences $\sigma_n\colon S_{n+1}\circ J_n^{n+1}\xrightarrow{\simeq}S_n$, and let $r_n\colon\rho_\omega\circ S_n\xrightarrow{\simeq}i_n\circ\rho_n$ be the finite-stage realization equivalences (\lk{proposition.25.2.3}{Proposition\nobreakspace 25.2.3\null }).
Write $\iota_n:=\iota_{n,n+1}\colon\Catn{n}\hookrightarrow\Catn{n+1}$ and $k_n\colon i_{n+1}\circ\iota_n\xrightarrow{\simeq}i_n$ (\lk{proposition.4.3.6}{Proposition\nobreakspace 4.3.6\null }).

\emph{Step~1: restriction of $\dagger$ to finite stages in $\Catn{\omega}$ and coherence.}
By \lk{section*.377}{Lemma\nobreakspace 4.3.9\null \nobreakspace\textup{{\textup  {(i)}}\null }}, $\dagger$ is an involutive autoequivalence of $\Catn{\omega}$ which, under $\Catn{\omega}\simeq\lim_n\Catn{n}$ with projections $j_n^*\colon\Catn{\omega}\to\Catn{n}$ (\lk{lemma.4.3.5}{Lemma\nobreakspace 4.3.5\null }, \lk{proposition.4.3.6}{Proposition\nobreakspace 4.3.6\null }), satisfies $j_n^*\circ\dagger\simeq\dagger_n\circ j_n^*$ for every $n\geq0$.
Since $\dagger$ and $\dagger_n$ are involutive autoequivalences (\lk{section*.377}{Lemma\nobreakspace 4.3.9\null \nobreakspace\textup{{\textup  {(i)}}\null }}, \lk{proposition.4.2.2}{Proposition\nobreakspace 4.2.2\null }) and $i_n\dashv j_n^*$ (\lk{proposition.4.3.6}{Proposition\nobreakspace 4.3.6\null }), composing adjunctions yields $i_n\circ\dagger_n\dashv\dagger_n^{-1}\circ j_n^*\simeq\dagger_n\circ j_n^*$ and $\dagger\circ i_n\dashv j_n^*\circ\dagger^{-1}\simeq j_n^*\circ\dagger$.
By uniqueness of left adjoints \cite[{Corollary~8.3.4.10, \href{https://kerodon.net/tag/04B7}{Tag\nobreakspace 04B7}}]{Lur18}, there is an equivalence $\delta_n\colon i_n\circ\dagger_n\xrightarrow{\simeq}\dagger\circ i_n$ in $\Fun(\Catn{n},\Catn{\omega})$.

Let $\theta_n\colon\dagger_{n+1}\circ\iota_n\xrightarrow{\simeq}\iota_n\circ\dagger_n$ be the equivalence of \lk{lemma.4.2.3}{Lemma\nobreakspace 4.2.3\null }.
Because $i_n\colon\Catn{n}\hookrightarrow\Catn{\omega}$ is fully faithful (\lk{proposition.4.3.6}{Proposition\nobreakspace 4.3.6\null }), postcomposition with $i_n$ embeds $\Fun(\Catn{n},\Catn{n})$ fully faithfully into $\Fun(\Catn{n},\Catn{\omega})$.
Using the equivalences $(k_n\dagger_n)\circ(i_{n+1}\theta_n)\colon i_{n+1}\circ\dagger_{n+1}\circ\iota_n\xrightarrow{\simeq}i_n\circ\dagger_n$ and $\delta_n\colon i_n\circ\dagger_n\xrightarrow{\simeq}\dagger\circ i_n$, we obtain equivalences of mapping spaces
\begin{align*}
  \Map_{\Fun(\Catn{n},\Catn{\omega})}\bigl(i_{n+1}\circ\dagger_{n+1}\circ\iota_n,\,\dagger\circ i_n\bigr)
  &\;\simeq\;
  \Map_{\Fun(\Catn{n},\Catn{\omega})}(i_n\circ\dagger_n,\,i_n\circ\dagger_n)\\
  &\;\simeq\;
  \Map_{\Fun(\Catn{n},\Catn{n})}(\dagger_n,\,\dagger_n).
\end{align*}
Because $\dagger_n$ belongs to the full subcategory $\Aut(\Catn{n})\hookrightarrow\Fun(\Catn{n},\Catn{n})$ of autoequivalences and $\Aut(\Catn{n})\simeq(\Z/2)^n$ is discrete (\lk{proposition.A.3.20}{Proposition\nobreakspace A.3.20\null }), the space $\Map_{\Fun(\Catn{n},\Catn{n})}(\dagger_n,\dagger_n)$ is contractible.
Hence the diagram
\[
  \dg{208}{257.72375pt}{28.68726pt}{27.8318pt}
\]
commutes in $\Fun(\Catn{n},\Catn{\omega})$.

\emph{Step~2: existence of $(\dagger,\beta)$ and Assertions~\lk{section*.3034}{\textup{{\textup  {(i)}}\null }}--\lk{section*.3035}{\textup{{\textup  {(ii)}}\null }}.}
Fix $n\geq0$.
By full faithfulness of $i_{n+1}\colon\Catn{n+1}\hookrightarrow\Catn{\omega}$ (\lk{proposition.4.3.6}{Proposition\nobreakspace 4.3.6\null }), the composite equivalence
\[
  \begin{aligned}
    i_{n+1}\circ\rho_{n+1}\circ J_n^{n+1}
    &\xrightarrow{\;r_{n+1}^{-1}J_n^{n+1}\;}
    \rho_\omega\circ S_{n+1}\circ J_n^{n+1}
    \xrightarrow{\;\rho_\omega\sigma_n\;}
    \rho_\omega\circ S_n\\
    &\xrightarrow{\;r_n\;}
    i_n\circ\rho_n
    \xrightarrow{\;k_n^{-1}\rho_n\;}
    i_{n+1}\circ\iota_n\circ\rho_n
  \end{aligned}
\]
in $\Fun(\Mol_n^+,\Catn{\omega})$ lifts to an equivalence $q_n\colon\rho_{n+1}\circ J_n^{n+1}\xrightarrow{\simeq}\iota_n\circ\rho_n$ in $\Fun(\Mol_n^+,\Catn{n+1})$ satisfying the homotopy
\begin{equation}\label{eq:gnerve-stable-dualities-stage}
  (k_n\rho_n)\circ(i_{n+1}q_n)\circ(r_{n+1}J_n^{n+1})\;\simeq\;r_n\circ(\rho_\omega\sigma_n).
\end{equation}
Let $d_n\colon\rho_n\circ\dagger_n\xrightarrow{\simeq}\dagger_n\circ\rho_n$ be the realization equivalence of \lk{section*.931}{Lemma\nobreakspace 8.5.8\null \nobreakspace\textup{{\textup  {(i)}}\null }}, and form the composite equivalence
\[
  \begin{aligned}
    \bar\tau_n
    &\;:=\;
    (q_n^{-1}\dagger_n)\circ(\iota_n d_n^{-1})\circ(\theta_n\rho_n)\circ(\dagger_{n+1}q_n)\circ(d_{n+1}J_n^{n+1})\\
    &\;\colon\;
    \rho_{n+1}\circ\dagger_{n+1}\circ J_n^{n+1}
    \xrightarrow{\;\simeq\;}
    \rho_{n+1}\circ J_n^{n+1}\circ\dagger_n
  \end{aligned}
\]
in $\Fun(\Mol_n^+,\Catn{n+1})$.
Both $\dagger_{n+1}\circ J_n^{n+1}$ and $J_n^{n+1}\circ\dagger_n$ preserve active and inert morphisms (\lk{section*.932}{Lemma\nobreakspace 8.5.8\null \nobreakspace\textup{{\textup  {(ii)}}\null }}, \lk{section*.879}{Proposition\nobreakspace 8.2.36\null \nobreakspace\textup{{\textup  {(iii)}}\null }}).
For every $n$-atom $A\in\Mol_n$, the molecule $\dagger_n A$ is an $n$-atom (\lk{construction.8.5.7}{Construction\nobreakspace 8.5.7\null }, \lk{section*.931}{Lemma\nobreakspace 8.5.8\null \nobreakspace\textup{{\textup  {(i)}}\null }}, \lk{section*.359}{Proposition\nobreakspace 4.2.2\null \nobreakspace\textup{{\textup  {(iii)}}\null }}), and the equivalences $r_{n+1}$, $i_{n+1}\bar\tau_n$, $i_{n+1}q_n$, and $k_n$ give $\rho_\omega(S_{n+1}(\dagger_{n+1}J_n^{n+1}A))\simeq i_n\rho_n(\dagger_n A)$.
Hence $S_{n+1}(\dagger_{n+1}J_n^{n+1}A)$ lies in $\Atom_\omega$ (\lk{section*.2922}{Corollary\nobreakspace 25.2.4\null \nobreakspace\textup{{\textup  {(ii)}}\null }}).
By full faithfulness of the structure functors $S_m$ (\lk{proposition.25.2.3}{Proposition\nobreakspace 25.2.3\null }) and reflection of atoms by every $J_m^{m+1}$ (\lk{lemma.25.5.1}{Lemma\nobreakspace 25.5.1\null }), the object $\dagger_{n+1}J_n^{n+1}A$ lies in the essential image of $\Atom_{n+1}\hookrightarrow(\Mol_{n+1}^+)^{\Inert}$ (\lk{definition.25.5.2}{Definition\nobreakspace 25.5.2\null }).
Since $\bar\tau_n$ is objectwise invertible, it is objectwise inert (\lk{proposition.1.2.2}{Proposition\nobreakspace 1.2.2\null }).
By \lk{theorem.8.5.5}{Theorem\nobreakspace 8.5.5\null }, $\bar\tau_n$ lifts to a natural transformation $\tau_n\colon\dagger_{n+1}\circ J_n^{n+1}\Rightarrow J_n^{n+1}\circ\dagger_n$ in $\Fun(\Mol_n^+,\Mol_{n+1}^+)$ with a homotopy $\rho_{n+1}\tau_n\simeq\bar\tau_n$.
For every $P\in\Mol_n^+$, the realization $\rho_{n+1}((\tau_n)_P)\simeq(\bar\tau_n)_P$ is invertible in $\Catn{n+1}$, so $(\tau_n)_P$ is invertible in $\Mol_{n+1}^+$ (\lk{section*.2921}{Corollary\nobreakspace 25.2.4\null \nobreakspace\textup{{\textup  {(i)}}\null }}).
Hence $\tau_n$ is an equivalence in $\Fun(\Mol_n^+,\Mol_{n+1}^+)$ (\lk{proposition.A.1.6}{Proposition\nobreakspace A.1.6\null }).

Define the equivalences
\[
  \alpha_n\;:=\;(\sigma_n\dagger_n)\circ(S_{n+1}\tau_n)
  \colon S_{n+1}\circ\dagger_{n+1}\circ J_n^{n+1}\xrightarrow{\;\simeq\;}S_n\circ\dagger_n
\]
in $\Fun(\Mol_n^+,\Mol_\omega^+)$ and
\[
  \beta_n\;:=\;(\dagger r_n^{-1})\circ(\delta_n\rho_n)\circ(i_n d_n)\circ(r_n\dagger_n)
  \colon\rho_\omega\circ S_n\circ\dagger_n\xrightarrow{\;\simeq\;}\dagger\circ\rho_\omega\circ S_n
\]
in $\Fun(\Mol_n^+,\Catn{\omega})$, and put
\[
  w_n\;:=\;(i_{n+1}\dagger_{n+1}q_n)\circ(i_{n+1}d_{n+1}J_n^{n+1})\circ(r_{n+1}\dagger_{n+1}J_n^{n+1}).
\]
We verify the compatibility homotopy $(\dagger\rho_\omega\sigma_n)\circ(\beta_{n+1}J_n^{n+1})\simeq\beta_n\circ(\rho_\omega\alpha_n)$ in $\Fun(\Mol_n^+,\Catn{\omega})$.
Expanding $\beta_n\circ(\rho_\omega\alpha_n)$, applying~\lk{equation.25.6}{Equation\nobreakspace 25.6\null } whiskered on the right by $\dagger_n$, naturality of $r_{n+1}$ along $\tau_n$, the lift witness $\rho_{n+1}\tau_n\simeq\bar\tau_n$, and naturality of $k_n$ along $d_n$ cancels $i_{n+1}q_n\dagger_n$ and $i_{n+1}\iota_n d_n$ and yields the equivalences
\[
  \begin{aligned}
    \beta_n\circ(\rho_\omega\alpha_n)
    &\;\simeq\;
    (\dagger r_n^{-1})\circ(\delta_n\rho_n)\circ(i_n d_n)\circ(k_n\rho_n\dagger_n)\\
    &\qquad\circ(i_{n+1}q_n\dagger_n)\circ(i_{n+1}\rho_{n+1}\tau_n)\circ(r_{n+1}\dagger_{n+1}J_n^{n+1})\\
    &\;\simeq\;
    (\dagger r_n^{-1})\circ\bigl(\delta_n\circ(k_n\dagger_n)\circ(i_{n+1}\theta_n)\bigr)\rho_n\circ w_n.
  \end{aligned}
\]
On the other hand, applying $\dagger$ to the identity $(\rho_\omega\sigma_n)\circ(r_{n+1}^{-1}J_n^{n+1})\simeq r_n^{-1}\circ(k_n\rho_n)\circ(i_{n+1}q_n)$ from~\lk{equation.25.6}{Equation\nobreakspace 25.6\null } and using naturality of $\delta_{n+1}$ along $q_n$ yields the equivalences
\[
  \begin{aligned}
    (\dagger\rho_\omega\sigma_n)\circ(\beta_{n+1}J_n^{n+1})
    &\;\simeq\;
    (\dagger r_n^{-1})\circ(\dagger k_n\rho_n)\circ(\dagger i_{n+1}q_n)\\
    &\qquad\circ(\delta_{n+1}\rho_{n+1}J_n^{n+1})\circ(i_{n+1}d_{n+1}J_n^{n+1})\circ(r_{n+1}\dagger_{n+1}J_n^{n+1})\\
    &\;\simeq\;
    (\dagger r_n^{-1})\circ\bigl((\dagger k_n)\circ(\delta_{n+1}\iota_n)\bigr)\rho_n\circ w_n.
  \end{aligned}
\]
Whiskering the commuting pentagon of Step~1 on the right by $\rho_n$ identifies these two composites.
Thus the square
\[
  \dg{209}{252.81445pt}{29.44211pt}{28.6934pt}
\]
commutes in $\Fun(\Mol_n^+,\Catn{\omega})$ for every $n\geq0$.

By the dual of \cite[{Proposition~7.6.5.16, \href{https://kerodon.net/tag/03J0}{Tag\nobreakspace 03J0}}]{Lur18}, the sequential colimit $\Mol_\omega^+=\colim_{n\in\N}\Mol_n^+$ is the coequalizer of $\id$ and $\coprod_{n\geq0}J_n^{n+1}$ on $\coprod_{n\geq0}\Mol_n^+$ in $\CatInf$.
For every $\cE\in\CatInf$, restriction along the functors $S_n$ therefore yields an equivalence, natural in $\cE$,
\[
  \Fun(\Mol_\omega^+,\cE)
  \;\xrightarrow{\;\simeq\;}\;
  \operatorname{Eq}\Bigl(
    \id,\,(J_\bullet^{\bullet+1})^*\colon
    \prod_{n\geq0}\Fun(\Mol_n^+,\cE)\rightrightarrows\prod_{n\geq0}\Fun(\Mol_n^+,\cE)
  \Bigr).
\]
Applying this equivalence to $\cE=\Mol_\omega^+$ with the functors $S_n\circ\dagger_n$ and the transition equivalences $\alpha_n$ defines a functor $\dagger\colon\Mol_\omega^+\to\Mol_\omega^+$ together with equivalences $\dagger\circ S_n\simeq S_n\circ\dagger_n$ compatible with $\alpha_n$, which proves~\lk{section*.3034}{\textup{{\textup  {(i)}}\null }}.
Applying the same equivalence to $\cE=\Fun(\Delta^1,\Catn{\omega})$ with the arrows $\beta_n$ and the commuting squares above defines a natural transformation $\beta\colon\rho_\omega\circ\dagger\Rightarrow\dagger\circ\rho_\omega$ in $\Fun(\Mol_\omega^+,\Catn{\omega})$ whose restriction along $S_n$ is $\beta_n$.
Because every $\beta_n$ is an equivalence and every object of $\Mol_\omega^+$ lies in the essential image of some $S_n$, the transformation $\beta$ is an equivalence (\lk{proposition.A.1.6}{Proposition\nobreakspace A.1.6\null }).
Every active map, inert map, or stable atom of $\Mol_\omega^+$ is the image under some $S_n$ of an active map, inert map, or $n$-atom of $\Mol_n^+$ (\lk{proposition.25.2.3}{Proposition\nobreakspace 25.2.3\null }, \lk{definition.25.5.2}{Definition\nobreakspace 25.5.2\null }), and $\dagger_n$ preserves each of these three classes (\lk{construction.8.5.7}{Construction\nobreakspace 8.5.7\null }, \lk{section*.932}{Lemma\nobreakspace 8.5.8\null \nobreakspace\textup{{\textup  {(ii)}}\null }}, \lk{section*.931}{Lemma\nobreakspace 8.5.8\null \nobreakspace\textup{{\textup  {(i)}}\null }}, \lk{section*.359}{Proposition\nobreakspace 4.2.2\null \nobreakspace\textup{{\textup  {(iii)}}\null }}).
This proves~\lk{section*.3035}{\textup{{\textup  {(ii)}}\null }}.

\emph{Step~3: uniqueness.}
The space of pairs $(F,\gamma)$ consisting of a functor $F\colon\Mol_\omega^+\to\Mol_\omega^+$ and an equivalence $\gamma\colon\rho_\omega\circ F\xrightarrow{\simeq}\dagger\circ\rho_\omega$ is the homotopy fibre $\fib_{\dagger\circ\rho_\omega}(\rho_{\omega*})$, which identifies via $\beta$ with the realization fibre $\mathcal L_1(\dagger)$ of \lk{section*.2959}{Corollary\nobreakspace 25.5.4\null \nobreakspace\textup{{\textup  {(i)}}\null }}.
By~\lk{section*.3035}{\textup{{\textup  {(ii)}}\null }} and \lk{section*.2959}{Corollary\nobreakspace 25.5.4\null \nobreakspace\textup{{\textup  {(i)}}\null }}, $\mathcal L_1(\dagger)$ is contractible.

\emph{Step~4: the involution.}
For every $\infty$-category $\cC$ in $\mathcal U_2$ that is locally in $\mathcal U_1$ and every object $X\in\cC$, let $G_\infty(\cC)\in\Fun(\Delta^{\op},\Spa(\mathcal U_2))$ be its Segal nerve (\lk{theorem.A.3.7}{Theorem\nobreakspace A.3.7\null }, applied in $\mathcal U_2$ by \lk{convention.1.1.1}{Convention\nobreakspace 1.1.1\null }), and form the pullback
\[
  \operatorname{End}_{\cC}(X)
  \;:=\;
  G_\infty(\cC)\mathop{\times}_{\cosk_0(G_\infty(\cC)_0)}\cosk_0(\ast)
\]
in $\Fun(\Delta^{\op},\Spa(\mathcal U_2))$ along the unit $G_\infty(\cC)\to\cosk_0(G_\infty(\cC)_0)$ of $\ev_{[0]}\dashv\cosk_0$ and the map induced by $\{X\}\to G_\infty(\cC)_0$.
In degree~$m\geq0$, $\operatorname{End}_{\cC}(X)_m$ is the homotopy fibre of $G_\infty(\cC)_m\to(G_\infty(\cC)_0)^{m+1}$ over $(X,\ldots,X)$, so $\operatorname{End}_{\cC}(X)_0\simeq\ast$, $\operatorname{End}_{\cC}(X)_1\simeq\Map_{\cC}(X,X)\in\Spa(\mathcal U_1)$, and the Segal condition for $G_\infty(\cC)$ gives $\operatorname{End}_{\cC}(X)_m\xrightarrow{\simeq}\Map_{\cC}(X,X)^m$.
Thus $\operatorname{End}_{\cC}(X)$ lies in the full subcategory $\mathsf{Mon}(\Spa(\mathcal U_1))\hookrightarrow\Fun(\Delta^{\op},\Spa(\mathcal U_1))$ of associative monoids in $\Spa(\mathcal U_1)$ (\lk{proposition.A.7.1}{Proposition\nobreakspace A.7.1\null }), functorially in $(\cC,X)$.

Write $C_2\in\mathsf{Mon}(\Spa(\mathcal U_1))$ for the nerve $N_\bullet(C_2)$ of the one-object groupoid $BC_2$, whose colimit in $\Spa$ is $BC_2$.
Since every element of $C_2$ squares to the identity, every morphism $N_\bullet(C_2)\to G_\infty(\cC)$ sends every $1$-simplex of $N_\bullet(C_2)$ to an equivalence in $\cC$ and hence factors uniquely through the levelwise monomorphism $G_\infty(\cC^{\simeq})\hookrightarrow G_\infty(\cC)$, which identifies with $\const_{\cC^{\simeq}}$ by \lk{proposition.A.3.9}{Proposition\nobreakspace A.3.9\null } and the Segal condition.
Together with $\ev_{[0]}\dashv\cosk_0$, this gives equivalences, natural in $(\cC,X)$,
\[
  \Map_{\mathsf{Mon}(\Spa(\mathcal U_1))}\bigl(C_2,\,\operatorname{End}_{\cC}(X)\bigr)
  \;\simeq\;
  \fib_X\Bigl(\ev_\ast\colon\Map_{\CatInf(\mathcal U_2)}(BC_2,\cC)\longrightarrow\cC^{\simeq}\Bigr),
\]
identifying monoid homomorphisms $C_2\to\operatorname{End}_{\cC}(X)$ with $C_2$-actions on $X$ in $\cC$.

Apply this construction to $\ev_1\colon\Fun(\Delta^1,\CatInf(\mathcal U_1))\to\CatInf(\mathcal U_1)$ at $\rho_\omega\colon\Mol_\omega^+\to\Catn{\omega}$ to obtain a morphism of monoids
\[
  \ev_1\colon
  \operatorname{End}_{\Fun(\Delta^1,\CatInf(\mathcal U_1))}(\rho_\omega)
  \longrightarrow
  \operatorname{End}_{\CatInf(\mathcal U_1)}(\Catn{\omega})
\]
in $\mathsf{Mon}(\Spa(\mathcal U_1))$.
The strict cell-reversal involution $\dagger$ of $\Theta$ induces a $C_2$-action on $\Catn{\omega}\hookrightarrow\PSh(\Theta)$ (\lk{section*.377}{Lemma\nobreakspace 4.3.9\null \nobreakspace\textup{{\textup  {(i)}}\null }}), hence a morphism $C_2\to\operatorname{End}_{\CatInf(\mathcal U_1)}(\Catn{\omega})$ in $\mathsf{Mon}(\Spa(\mathcal U_1))$.
Because limits in $\Fun(\Delta^{\op},\Spa(\mathcal U_1))$ are computed degreewise \cite[{dual of Proposition~7.1.8.2, \href{https://kerodon.net/tag/05QG}{Tag\nobreakspace 05QG}}]{Lur18} and commute with finite products in $\Spa(\mathcal U_1)$, the full subcategory $\mathsf{Mon}(\Spa(\mathcal U_1))\hookrightarrow\Fun(\Delta^{\op},\Spa(\mathcal U_1))$ is closed under all limits.
Moreover, the forgetful functor $\ev_{[1]}\colon\mathsf{Mon}(\Spa(\mathcal U_1))\to\Spa(\mathcal U_1)$ preserves limits and, by the Segal product equivalences and \lk{proposition.A.1.6}{Proposition\nobreakspace A.1.6\null }, detects equivalences.
Form the pullback
\[
  G\;:=\;
  \operatorname{End}_{\Fun(\Delta^1,\CatInf(\mathcal U_1))}(\rho_\omega)
  \mathop{\times}_{\operatorname{End}_{\CatInf(\mathcal U_1)}(\Catn{\omega})}
  C_2
\]
in $\mathsf{Mon}(\Spa(\mathcal U_1))$, with projection $p\colon G\to C_2$.

By the twisted-arrow end formula \cite[{Proposition~5.1}]{HGN17} on $\Delta^1$, we have equivalences
\begin{align*}
  \operatorname{End}_{\Fun(\Delta^1,\CatInf(\mathcal U_1))}(\rho_\omega)_1
  &\;\simeq\;
  \Map_{\Fun(\Delta^1,\CatInf(\mathcal U_1))}(\rho_\omega,\rho_\omega)\\
  &\;\simeq\;
  \Map_{\CatInf}(\Mol_\omega^+,\Mol_\omega^+)
  \mathop{\times}_{\Map_{\CatInf}(\Mol_\omega^+,\Catn{\omega})}
  \Map_{\CatInf}(\Catn{\omega},\Catn{\omega}),
\end{align*}
under which $\ev_1$ is the projection onto the second factor.
Because $\ev_{[1]}$ preserves pullbacks, the fibres of $p_1\colon G_1\to C_2$ over $1$ and $\dagger$ identify, via $\id_{\rho_\omega}$ and $\beta$, with the realization fibres $\mathcal L_1(\id_{\Mol_\omega^+})$ and $\mathcal L_1(\dagger)$, both of which are contractible by~\lk{section*.3035}{\textup{{\textup  {(ii)}}\null }} and \lk{section*.2959}{Corollary\nobreakspace 25.5.4\null \nobreakspace\textup{{\textup  {(i)}}\null }}.
Since $C_2$ is discrete, $p_1$ is an equivalence in $\Spa(\mathcal U_1)$, so $p\colon G\to C_2$ is an equivalence in $\mathsf{Mon}(\Spa(\mathcal U_1))$.
Composing $p^{-1}$ with the projection $G\to\operatorname{End}_{\Fun(\Delta^1,\CatInf(\mathcal U_1))}(\rho_\omega)$ yields a morphism $C_2\to\operatorname{End}_{\Fun(\Delta^1,\CatInf(\mathcal U_1))}(\rho_\omega)$ over $\operatorname{End}_{\CatInf(\mathcal U_1)}(\Catn{\omega})$, hence a $C_2$-action on $\rho_\omega$ in $\Fun(\Delta^1,\CatInf(\mathcal U_1))$ lifting the $C_2$-action on $\Catn{\omega}$.
Its value on the nonidentity element of $C_2$ lies in the contractible fibre $\mathcal L_1(\dagger)$ containing $(\dagger,\beta)$.
This proves~\lk{section*.3036}{\textup{{\textup  {(iii)}}\null }}.
\end{proof}

\begin{lemma}[Coherent anti-monoidality of the Campion dualities]
\label{lem:gnerve-campion-dualities-coherent}
Let $\dagger$ be the odd or the even duality of $\Catn{\omega}$ (\lk{section*.377}{Lemma\nobreakspace 4.3.9\null \nobreakspace\textup{{\textup  {(i)}}\null }}).
The space of monoidal equivalences
\[
  \bigl(\Catn{\omega},\otimes^{\mathrm{Cam}},c_0\bigr)
  \xrightarrow{\ \simeq\ }
  \bigl(\Catn{\omega},(\otimes^{\mathrm{Cam}})^{\rev},c_0\bigr)
\]
with underlying functor~$\dagger$ is contractible.
\end{lemma}
\begin{proof}[prf:gnerve-campion-dualities-coherent]
Let $j\colon\square\to\Catn{\omega}$ be Campion's canonical functor, which is strong monoidal (\lk{section*.3111}{Proposition\nobreakspace A.8.8\null \nobreakspace\textup{{\textup  {(ii)}}\null }}).

\emph{Step~1: restriction to cubes.}
The category $\Catn{\omega}$ is cocomplete, and the reversed product is biclosed (\lk{proposition.4.3.6}{Proposition\nobreakspace 4.3.6\null }, \lk{proposition.A.8.7}{Proposition\nobreakspace A.8.7\null }).
Restriction along~$j$ therefore identifies the cocontinuous strong monoidal functors from $\otimes^{\mathrm{Cam}}$ to $(\otimes^{\mathrm{Cam}})^{\rev}$ with the strong monoidal functors from~$\square$ whose underlying functor extends cocontinuously (\lk{section*.3112}{Proposition\nobreakspace A.8.8\null \nobreakspace\textup{{\textup  {(iii)}}\null }}).
The cubes are dense, so restriction also identifies the cocontinuous endofunctors of $\Catn{\omega}$ with the functors $\square\to\Catn{\omega}$ that extend cocontinuously (\lk{section*.3110}{Proposition\nobreakspace A.8.8\null \nobreakspace\textup{{\textup  {(i)}}\null }}).
Since $\dagger$ is a cocontinuous equivalence, the space in the lemma is thus the space of strong monoidal structures on
\[
  \dagger\circ j\colon(\square,\otimes)\longrightarrow\bigl(\Catn{\omega},(\otimes^{\mathrm{Cam}})^{\rev},c_0\bigr).
\]

\emph{Step~2: structures on $\dagger\circ j$.}
The duality fixes $c_0$ and~$c_1$ (\lk{section*.357}{Proposition\nobreakspace 4.2.2\null \nobreakspace\textup{{\textup  {(i)}}\null }}) and reverses tensor products (\lk{section*.386}{Lemma\nobreakspace 4.3.14\null \nobreakspace\textup{{\textup  {(ii)}}\null }}), so it carries every Gray cube to a Gray cube of the same dimension.
Hence $\dagger\circ j$ takes values in the full subcategory of Gray cubes.
This subcategory is closed under the reversed product, its mapping spaces are discrete, and its objects have no nontrivial automorphisms (\lk{lemma.25.3.4}{Lemma\nobreakspace 25.3.4\null }, \lk{section*.2954}{Lemma\nobreakspace 25.4.9\null \nobreakspace\textup{{\textup  {(ii)}}\null }}).
A strong monoidal structure on $\dagger\circ j$ therefore consists of a unit isomorphism and of natural isomorphisms
\[
  \dagger j(K\otimes L)\simeq\dagger j(L)\otimes^{\mathrm{Cam}}\dagger j(K)
\]
that satisfy the associativity and unit axioms.
Such isomorphisms exist by \lk{section*.386}{Lemma\nobreakspace 4.3.14\null \nobreakspace\textup{{\textup  {(ii)}}\null }}.
They are unique and satisfy the axioms, because two isomorphisms with the same source and target cubes are equal.
\end{proof}

\begin{corollary}[Anti-monoidality of odd and even dualities on $\Mol_\omega^+$]
\label{cor:mpup-dualities-anti-monoidal}
Let $\dagger\in\{(-)^{\opd{\mathrm{odd}}},(-)^{\opd{\mathrm{even}}}\}$, with its involution on $\Mol_\omega^+$ and the equivalence $\beta\colon\rho_\omega\circ\dagger\simeq\dagger\circ\rho_\omega$ of \lk{lemma.25.7.3}{Lemma\nobreakspace 25.7.3\null }, and let
\[
  \dagger^{\mathrm{Cam}}\colon
  \bigl(\Catn{\omega},\otimes^{\mathrm{Cam}},c_0\bigr)
  \xrightarrow{\ \simeq\ }
  \bigl(\Catn{\omega},(\otimes^{\mathrm{Cam}})^{\rev},c_0\bigr)
\]
be its monoidal lift on $\Catn{\omega}$ (\lk{lemma.25.7.4}{Lemma\nobreakspace 25.7.4\null }).
Then $\dagger$ lifts uniquely up to contractible choice over $\dagger^{\mathrm{Cam}}$ to a monoidal equivalence
\[
  \bigl(\Mol_\omega^+,\otimes^{\mathrm{geo}},c_0\bigr)
  \xrightarrow{\ \simeq\ }
  \bigl(\Mol_\omega^+,(\otimes^{\mathrm{geo}})^{\rev},c_0\bigr).
\]
Here a lift $H$ over $\dagger^{\mathrm{Cam}}$ includes a monoidal equivalence $\rho_\omega\circ H\simeq\dagger^{\mathrm{Cam}}\circ\rho_\omega$ with underlying equivalence~$\beta$.
\end{corollary}
\begin{proof}[prf:mpup-dualities-anti-monoidal]
Transport the reversed tensor along $\dagger$ to obtain
\[
  X\otimes'Y=(Y^\dagger\otimes^{\mathrm{geo}}X^\dagger)^\dagger .
\]
By construction $\dagger\colon(\Mol_\omega^+,\otimes',c_0)\to(\Mol_\omega^+,(\otimes^{\mathrm{geo}})^{\rev},c_0)$ is a monoidal equivalence.
Compose it with the realization~$\rho_\omega$, which is strong monoidal also for the reversed tensors (\lk{lemma.25.7.1}{Lemma\nobreakspace 25.7.1\null }), and with the inverse of $\dagger^{\mathrm{Cam}}$.
The result is a strong monoidal functor
\[
  \bigl(\Mol_\omega^+,\otimes',c_0\bigr)\longrightarrow\bigl(\Catn{\omega},\otimes^{\mathrm{Cam}},c_0\bigr),
\]
and $\beta$ identifies its underlying functor with~$\rho_\omega$.
So $\otimes'$ and this functor form a point of $\mathcal M_{\mathrm{Gray}}(\Mol_\omega^+)$ (\lk{notation.25.5.6}{Notation\nobreakspace 25.5.6\null }), and $\otimes^{\mathrm{geo}}$ with its realization forms another one.

A path from the second point to the first is a monoidal equivalence $(\Mol_\omega^+,\otimes^{\mathrm{geo}},c_0)\simeq(\Mol_\omega^+,\otimes',c_0)$ over the identity of $\Mol_\omega^+$ that is compatible with the two realizations.
Composition with~$\dagger$ identifies these paths with the asserted lifts.
The space of paths is contractible by \lk{section*.3030}{Theorem\nobreakspace 25.7.2\null \nobreakspace\textup{{\textup  {(i)}}\null }}.
\end{proof}

\begin{corollary}
\label{cor:gnerve-escaping-nerve}
The Day convolution of the geometric tensor descends along the functor in~\lk{section*.3040}{\textup{{\textup  {(i)}}\null }}, and the resulting product on $\Seg(\Theta)$ descends further along the functors in~\lk{section*.3041}{\textup{{\textup  {(ii)}}\null }} and~\lk{section*.3042}{\textup{{\textup  {(iii)}}\null }}, with the Campion tensors in the targets (\lk{theorem.25.7.2}{Theorem\nobreakspace 25.7.2\null }, \lk{corollary.25.6.29}{Corollary\nobreakspace 25.6.29\null }).
All these tensors preserve small colimits separately in each variable.
\begin{enumerate}[label=\textup{(\roman*)}]
  \item\ilb{item:gnerve-escaping-nerve-descent-segal}
  The Segal reflector $\Lseg_{\Mol_\omega^+}$, with target $\bigl(\Seg(\Theta),\,\otimes^{\mathrm{Cam}},\,c_0\bigr)$.
  \item\ilb{item:gnerve-escaping-nerve-descent-univalent}
  The univalent reflector $\Luniv$, with target $(\Catn{\omega},\otimes^{\mathrm{Cam}},c_0)$.
  \item\ilb{item:gnerve-escaping-nerve-descent-truncation}
  The $n$-truncation $L_n$ (\lk{section*.2930}{Lemma\nobreakspace 25.2.8\null \nobreakspace\textup{{\textup  {(ii)}}\null }}) and its composite $\Luniv_n\circ L_n$ with the univalent reflector, with targets $\bigl(\Seg(\Theta_n),\,\otimes_n\bigr)$ and $\bigl(\Catn{n},\,\otimes^{\mathrm{Cam}}_n\bigr)$ (\lk{section*.3026}{Corollary\nobreakspace 25.6.29\null \nobreakspace\textup{{\textup  {(ii)}}\null }}).
\end{enumerate}
\end{corollary}
\begin{proof}[prf:gnerve-escaping-nerve]
Apply \lk{theorem.25.6.4}{Theorem\nobreakspace 25.6.4\null } followed by \lk{section*.3025}{Corollary\nobreakspace 25.6.29\null \nobreakspace\textup{{\textup  {(i)}}\null }} for~\lk{section*.3040}{\textup{{\textup  {(i)}}\null }} and \lk{section*.3026}{Corollary\nobreakspace 25.6.29\null \nobreakspace\textup{{\textup  {(ii)}}\null }} for~\lk{section*.3041}{\textup{{\textup  {(ii)}}\null }} and~\lk{section*.3042}{\textup{{\textup  {(iii)}}\null }}.
\end{proof}

\begin{lemma}[Adapted tame windows and frames for a product stratum]
\label{lem:gnerve-gray-window-frames}
Let $a,b\geq1$, let $X\in\PastR{a}_0$ and $Y\in\PastR{b}_0$, and let $(A_1,A_2;A)$ be an adapted frame triple for $(X,Y)$ (\lk{notation.24.5.9}{Notation\nobreakspace 24.5.9\null }).
Let $S\in\pi_0\Str_i(X)$ and $T\in\pi_0\Str_j(Y)$ correspond to generators $e\in\Gen_i(\mol X)$ and $e'\in\Gen_j(\mol Y)$ (\lk{corollary.20.6.13}{Corollary\nobreakspace 20.6.13\null }), with representing atomic windows $w_S\colon A_S\inertto X$ and $w_T\colon A_T\inertto Y$ (\lk{theorem.20.2.5}{Theorem\nobreakspace 20.2.5\null }).
Then there exist:
\begin{enumerate}[label=\textup{(\arabic*)}]
  \item\ilb{item:gnerve-gray-window-frames-zooms}
  the following representatives, points, and zigzags:
  \begin{enumerate}[label=\textup{(\alph*)}]
    \item fixed-cube tame representatives
    \[
      \begin{aligned}
        \widetilde w_S&\in(\CoreCh_1^{\mathrm{fix,tame}})_0\subseteq\Past_{\mathrm{tame}}^+(\FlagR{a}\times\DSt{1}),\\
        \widetilde w_T&\in(\CoreCh_1^{\mathrm{fix,tame}})_0\subseteq\Past_{\mathrm{tame}}^+(\FlagR{b}\times\DSt{1}),
      \end{aligned}
    \]
    constant in $T_1\in[0,1]$ on $D_1\times\DSt{1}$, with paths $\alpha_1\colon\widetilde w_S\leadsto w_S$ in $(\PastR[+]{a})^{\Inert}_1$ and $\alpha_2\colon\widetilde w_T\leadsto w_T$ in $(\PastR[+]{b})^{\Inert}_1$;
    \item points $p_0\in S_0\cap\operatorname{int}(D_1)$ and $q_0\in T_0\cap\operatorname{int}(D_1)$, where $S_0$ is the unique codimension-$i$ stratum of $\widetilde w_S|_{e_0}$ and $T_0$ is the unique codimension-$j$ stratum of $\widetilde w_T|_{e_0}$;
    \item finite zigzags $\zeta_1\colon X':=\widetilde w_S|_{e_1}\leadsto X$ in $\Past_{\mathrm{tame}}^+(\FlagR{a}\times\Delta^1)$ and $\zeta_2\colon Y':=\widetilde w_T|_{e_1}\leadsto Y$ in $\Past_{\mathrm{tame}}^+(\FlagR{b}\times\Delta^1)$ that represent the paths $\alpha_1|_{e_1}$ and $\alpha_2|_{e_1}$ and transport the strata $S'\in\pi_0\Str_i(X')$ and $T'\in\pi_0\Str_j(Y')$ containing $p_0$ and~$q_0$ to $S$ and~$T$;
  \end{enumerate}
  \item\ilb{item:gnerve-gray-window-frames-frames}
  flag-positive linear maps $A'_1\in\mathrm{GL}^{>0}(\FlagR{a},\R^a)$ and $A'_2\in\mathrm{GL}^{>0}(\FlagR{b},\R^b)$ such that, setting $(d_1,d_2)=(a,b)$, $(U_1,U_2)=(X,Y)$, and $(v_1,v_2)=(\widetilde w_S,\widetilde w_T)$, for each $\ell\in\{1,2\}$:
  \begin{enumerate}[label=\textup{(\alph*)}]
    \item $A'_\ell v_\ell\in\Past_{\mathrm{alt}}^+(\R^{d_\ell}\times\DSt{1})$;
    \item $A'_\ell U_\ell\in\Past_{\mathrm{alt}}^+(\R^{d_\ell})$;
    \item for every $1$-simplex $\sigma$ of $\zeta_\ell$, $A'_\ell\sigma\in\Past_{\mathrm{alt}}^+(\R^{d_\ell}\times\Delta^1)$;
    \item $Q_\ell:=A_\ell(A'_\ell)^{-1}\in\mathrm{GL}_{d_\ell}^{>0}$.
  \end{enumerate}
\end{enumerate}
\end{lemma}
\begin{proof}[prf:gnerve-gray-window-frames]
\emph{Assertion~\lk{section*.3044}{\textup{{\textup  {(1)}}\null }}.}
We construct the data for~$S$; those for~$T$ are constructed in the same way.

\emph{Step~1: the representative.}
By \lk{lemma.25.1.2}{Lemma\nobreakspace 25.1.2\null } there are a fixed-cube tame representative $\widetilde w_S\in(\CoreCh_1^{\mathrm{fix,tame}})_0$, constant in $T_1\in[0,1]$ on $D_1\times\DSt{1}$, and a path $\alpha_1\colon\widetilde w_S\leadsto w_S$ in $(\PastR[+]{a})^{\Inert}_1$.

\emph{Step~2: the point $p_0$.}
By condition~\textup{(S-Esc)} of \lk{definition.19.2.1}{Definition\nobreakspace 19.2.1\null } at $e_0$, $\widetilde w_S|_{e_0}$ is the outward continuation of a normal family on $D_1=[-1,1]^a$ of some collar width $\delta\in(0,1)$.
So $\widetilde w_S|_{e_0}\in\Past(\FlagR{a})$ has end radius $1-\delta$, and it is invariant under translation in each coordinate~$x_k$ on $\{x_k>1-\delta\}$ and on $\{x_k<-1+\delta\}$ (\lk{section*.2072}{Lemma\nobreakspace 17.1.14\null \nobreakspace\textup{{\textup  {(ii)}}\null }}).
Let $x\in S_0$.
Then $\abs{x_k}\leq1-\delta$ for $1\leq k\leq i$ (\lk{section*.1514}{Lemma\nobreakspace 13.6.10\null \nobreakspace\textup{{\textup  {(i)}}\null }}).
Every coordinate with $x_k>1-\delta$ can be moved to $1-\tfrac12\delta$ without leaving~$S_0$, and every coordinate with $x_k<-1+\delta$ can be moved to $-1+\tfrac12\delta$.
This gives a point $p_0\in S_0\cap\operatorname{int}(D_1)$.

\emph{Step~3: the stratum $S'$.}
Since $\widetilde w_S$ is constant in~$T_1$ on~$D_1$, the point $p_0$ lies in a codimension-$i$ stratum of every fibre of~$\widetilde w_S$.
So $t\mapsto(p_0,t)$ is an exit section of constant fibre dimension $a-i$, and it is cocartesian (\lk{construction.20.4.2}{Construction\nobreakspace 20.4.2\null }, \lk{section*.2479}{Theorem\nobreakspace 20.4.25\null \nobreakspace\textup{{\textup  {(ii)}}\null }}).
Hence transport along~$\widetilde w_S$ carries $S_0$ to the stratum~$S'$ of~$X'$ that contains~$p_0$.

The source $\widetilde w_S|_{e_0}$ is $i$-atomic by the path~$\alpha_1$ (\lk{definition.20.2.2}{Definition\nobreakspace 20.2.2\null }), and its identity window corresponds to the points of its central stratum~$S_0$ (\lk{lemma.20.6.1}{Lemma\nobreakspace 20.6.1\null }, \lk{proposition.20.6.2}{Proposition\nobreakspace 20.6.2\null }).
By naturality, the window $\widetilde w_S$ of~$X'$ corresponds to~$S'$, and $\alpha_1|_{e_1}$ transports $S'$ to the stratum of~$X$ that corresponds to~$w_S$.
This stratum is~$S$.

\emph{Step~4: the zigzag.}
The map $\iota_0\colon\Past_{\mathrm{tame}}^+(\FlagR{a})_0\xrightarrow{\simeq}\PastR[+]{a}_0$ is a weak homotopy equivalence (\lk{theorem.24.4.47}{Theorem\nobreakspace 24.4.47\null }), so $\alpha_1|_{e_1}$ is represented by a finite zigzag $\zeta_1\colon X'\leadsto X$ in $\Past_{\mathrm{tame}}^+(\FlagR{a}\times\Delta^1)$.
It transports $S'$ to~$S$ by Step~3 (\lk{section*.2486}{Proposition\nobreakspace 20.5.5\null \nobreakspace\textup{{\textup  {(iii)}}\null }}).

\emph{Assertion~\lk{section*.3045}{\textup{{\textup  {(2)}}\null }}.}
Fix $\ell\in\{1,2\}$, and apply \lk{corollary.24.2.40}{Corollary\nobreakspace 24.2.40\null } in dimension~$d_\ell$ to the finite list consisting of $v_\ell$, $U_\ell$, and the $1$-simplices of $\zeta_\ell$, with $\mathcal F=\{A_\ell\}$.
It gives a QR frame $A'_\ell\in\mathrm{GL}^{>0}(\FlagR{d_\ell},\R^{d_\ell})$ with the four properties.
\end{proof}

\begin{lemma}[Clamping transport realizes the product window at the product stratum]
\label{lem:gnerve-gray-frame-transport}
Let $a,b\geq1$, let $X\in\PastR{a}_0$ and $Y\in\PastR{b}_0$, let $(A_1,A_2;A)$ be an adapted frame triple for $(X,Y)$, and let $S\in\pi_0\Str_i(X)$ and $T\in\pi_0\Str_j(Y)$ have atomic windows $w_S,w_T$.
Let $\widetilde w_S,\widetilde w_T,S_0,T_0,X',Y',\zeta_1,\zeta_2,A'_1,A'_2,Q_1,Q_2$ be produced by \lk{lemma.25.7.7}{Lemma\nobreakspace 25.7.7\null }, and set $M:=M(A_1,A_2;A)$, $M':=M(A'_1,A'_2;A)$, $W:=M(Y\times X)$, and $W':=M'(Y\times X)$ (\lk{notation.24.5.9}{Notation\nobreakspace 24.5.9\null }).
\begin{enumerate}[label=\textup{(\roman*)}]
  \item\ilb{item:gnerve-gray-frame-transport-product}
  The inert tame family $W_{S,T}:=M'(\widetilde w_T\times_{\DSt{1}}\widetilde w_S)\in\Past_{\mathrm{tame}}^+(\FlagR{a+b}\times\DSt{1})$ represents $w_S\otimes^{\mathrm{geo}}w_T$, with underlying functor $\rho_a(\mol w_S)\otimes^{\mathrm{Cam}}\rho_b(\mol w_T)$ under $\rho_\omega$ (\lk{lemma.25.7.1}{Lemma\nobreakspace 25.7.1\null }).
  Its source $W_{S,T}|_{e_0}$ is $(i+j)$-atomic, with unique codimension-$(i+j)$ stratum $M'(T_0\times S_0)$.
  Transport along $W_{S,T}$, followed by the zigzags $M'(\zeta_2\times X')$ and $M'(Y\times\zeta_1)$, carries this stratum to the stratum $M'(T\times S)$ of~$W'$.
  \item\ilb{item:gnerve-gray-frame-transport-clamping}
  The clamping isotopy $h_{\mathrm{clamp}}\colon W\leadsto W'$ induced by $Q_1^{-1}$ and $Q_2^{-1}$ compares the frame triples $(A_1,A_2;A)$ and $(A'_1,A'_2;A)$ with nullhomotopic input loops.
  Transport along its reverse sends the window $w_S\otimes^{\mathrm{geo}}w_T$ of~$W'$ to a window of $S\otimes_M T$ in~$W$.
\end{enumerate}
\end{lemma}
\begin{proof}[prf:gnerve-gray-frame-transport]
\emph{Assertion~\lk{section*.3047}{\textup{{\textup  {(i)}}\null }}.}
\emph{Step~1: the family $W_{S,T}$.}
The frames $A'_1$ and $A'_2$ are adapted to $\widetilde w_S$ and~$\widetilde w_T$ (\lk{section*.3045}{Lemma\nobreakspace 25.7.7\null \nobreakspace\textup{{\textup  {(2)}}\null }}).
By \lk{corollary.24.5.10}{Corollary\nobreakspace 24.5.10\null }, $W_{S,T}$ therefore represents $\widetilde w_S\otimes^{\mathrm{geo}}\widetilde w_T\simeq w_S\otimes^{\mathrm{geo}}w_T$, and $\rho_\omega$ maps it to $\rho_a(\mol w_S)\otimes^{\mathrm{Cam}}\rho_b(\mol w_T)$ (\lk{lemma.25.7.1}{Lemma\nobreakspace 25.7.1\null }).
The same product has an inert representative in $\PastR[+]{a+b}$ (\lk{theorem.25.1.4}{Theorem\nobreakspace 25.1.4\null }).
Since $S_{a+b}$ is fully faithful (\lk{proposition.25.2.7}{Proposition\nobreakspace 25.2.7\null }), $W_{S,T}$ is equivalent to this representative.
Hence $W_{S,T}$ is inert (\lk{section*.2365}{Lemma\nobreakspace 19.5.3\null \nobreakspace\textup{{\textup  {(i)}}\null }}).

\emph{Step~2: its source.}
The sources of $w_S$ and~$w_T$ are stable atoms of effective dimensions $i$ and~$j$, so $W_{S,T}|_{e_0}$ is a stable atom of effective dimension $i+j$ (\lk{section*.3031}{Theorem\nobreakspace 25.7.2\null \nobreakspace\textup{{\textup  {(ii)}}\null }}).
In other words, it is $(i+j)$-atomic (\lk{section*.2434}{Theorem\nobreakspace 20.2.5\null \nobreakspace\textup{{\textup  {(i)}}\null }}).
The set $M'(T_0\times S_0)$ is a stratum of codimension $i+j$, hence the only one (\lk{lemma.20.6.1}{Lemma\nobreakspace 20.6.1\null }).

\emph{Step~3: transport along $W_{S,T}$.}
Both representatives are constant in~$T_1$ on $\operatorname{int}(D_1)\times\DSt{1}$, so the constant section $t\mapsto(M'(q_0,p_0),t)$ of $W_{S,T}$ has constant fibre dimension $a+b-i-j$.
It is cocartesian (\lk{construction.20.4.2}{Construction\nobreakspace 20.4.2\null }, \lk{section*.2479}{Theorem\nobreakspace 20.4.25\null \nobreakspace\textup{{\textup  {(ii)}}\null }}) and carries $M'(T_0\times S_0)$ to the stratum $M'(T'\times S')$ of $M'(Y'\times X')$.

\emph{Step~4: transport along the zigzags.}
By \lk{corollary.24.5.10}{Corollary\nobreakspace 24.5.10\null } for the frames $(A'_1,A'_2;A)$, the finite zigzags $M'(\zeta_2\times X')$ and $M'(Y\times\zeta_1)$ in $\Past_{\mathrm{tame}}^+(\FlagR{a+b}\times\Delta^1)$ represent $X'\otimes^{\mathrm{geo}}\zeta_2$ and $\zeta_1\otimes^{\mathrm{geo}}Y$.
Their endpoints match strictly (\lk{lemma.24.5.8}{Lemma\nobreakspace 24.5.8\null }).
They transport $M'(T'\times S')$ first to $M'(T\times S')$ and then to $M'(T\times S)$ (\lk{section*.2486}{Proposition\nobreakspace 20.5.5\null \nobreakspace\textup{{\textup  {(iii)}}\null }}).

\emph{Assertion~\lk{section*.3048}{\textup{{\textup  {(ii)}}\null }}.}
\emph{Step~1: the isotopy.}
Put $Z_1:=A_1X\in\Past_{\mathrm{alt}}^+(\R^a)$ and $Z_2:=A_2Y\in\Past_{\mathrm{alt}}^+(\R^b)$, so $A'_1X=Q_1^{-1}Z_1$ and $A'_2Y=Q_2^{-1}Z_2$.
Factor $Q_1^{-1}$ and $Q_2^{-1}$ into elementary factors (\lk{corollary.24.2.22}{Corollary\nobreakspace 24.2.22\null }), and let $H_1\colon\id\Rightarrow Q_1^{-1}$ on $\Past_{\mathrm{alt}}^+(\R^a)$ and $H_2\colon\id\Rightarrow Q_2^{-1}$ on $\Past_{\mathrm{alt}}^+(\R^b)$ be the resulting clamping homotopies (\lk{corollary.24.2.31}{Corollary\nobreakspace 24.2.31\null }).
Evaluating at $Z_1$ and $Z_2$ gives clamping isotopies
\[
  h_1:=H_1(Z_1)\colon Z_1\leadsto A'_1X,
  \qquad
  h_2:=H_2(Z_2)\colon Z_2\leadsto A'_2Y
\]
with endpoint maps $Q_1^{-1}$ and $Q_2^{-1}$ (\lk{lemma.24.2.30}{Lemma\nobreakspace 24.2.30\null }).
Their pushforward $h_{\mathrm{clamp}}:=A^{-1}(h_2\times_{\Delta^1}h_1)\in\Past_{\mathrm{tame}}^+(\FlagR{a+b}\times\Delta^1)$ is a stratum-preserving PL isotopy from $W$ to~$W'$.
Its endpoint map $A^{-1}(Q_2^{-1}\oplus Q_1^{-1})A=M'M^{-1}$ sends $S\otimes_M T=M(T\times S)$ to $M'(T\times S)$.

\emph{Step~2: the comparison of the frame triples.}
Let $m\colon\Past_{\mathrm{alt}}^+(\R^a)\times\Past_{\mathrm{alt}}^+(\R^b)\to\Past_{\mathrm{alt}}^+(\R^{a+b})$ be the reversed product $m(Z,Z')=Z'\times Z$ (\lk{proposition.24.2.27}{Proposition\nobreakspace 24.2.27\null }), and write $\Phi_B=\iota\circ B^{-1}$ for a flag-positive frame~$B$ (\lk{proposition.24.5.2}{Proposition\nobreakspace 24.5.2\null }).
The two frame triples define the maps
\[
  \mathbf A:=\bigl(\Phi_{A_1},\,\Phi_{A_2};\,\Phi_A\circ m\bigr),
  \qquad
  \mathbf A':=\bigl(\Phi_{A'_1},\,\Phi_{A'_2};\,\Phi_A\circ m\bigr)
\]
on $\Past_{\mathrm{alt}}^+(\R^a)\times\Past_{\mathrm{alt}}^+(\R^b)$, which are the legs of the fixed-frame spans of \lk{lemma.24.5.8}{Lemma\nobreakspace 24.5.8\null }.
Since $(A'_\ell)^{-1}Q_\ell^{-1}=A_\ell^{-1}$, the homotopies $\eta_\ell:=\Phi_{A'_\ell}\circ H_\ell\colon\Phi_{A'_\ell}\Rightarrow\Phi_{A_\ell}$ for $\ell\in\{1,2\}$ form a natural homotopy $\xi:=(\eta_1,\eta_2;\id)\colon\mathbf A'\Rightarrow\mathbf A$.
It is given by a path in $\mathrm{Equiv}^{\mathrm{pos}}_a\times\mathrm{Equiv}^{\mathrm{pos}}_b\times\mathrm{Equiv}^{\mathrm{pos}}_{a+b}$.
This space is contractible (\lk{proposition.24.5.2}{Proposition\nobreakspace 24.5.2\null }), so $\xi$ agrees up to homotopy with every comparison of $\mathbf A'$ and $\mathbf A$ through flag-positive frames.

\emph{Step~3: the input loops.}
The path $\xi^{-1}_{(Z_1,Z_2)}$ followed by $\mathbf A'(h_1,h_2)$ compares the representatives $W$ and~$W'$ of $X\otimes^{\mathrm{geo}}Y$.
Its output is homotopic to~$h_{\mathrm{clamp}}$.
Since $\Phi_{A'_\ell}(h_\ell)=\eta_{\ell,Z_\ell}$, its inputs are the loops
\[
  \eta_{1,Z_1}^{-1}\cdot\Phi_{A'_1}(h_1)=\eta_{1,Z_1}^{-1}\cdot\eta_{1,Z_1}\simeq\const_X,
  \qquad
  \eta_{2,Z_2}^{-1}\cdot\Phi_{A'_2}(h_2)=\eta_{2,Z_2}^{-1}\cdot\eta_{2,Z_2}\simeq\const_Y.
\]
So both input loops are nullhomotopic, and they act trivially on $w_S$ and~$w_T$.
By~\lk{section*.3047}{\textup{{\textup  {(i)}}\null }}, $w_S\otimes^{\mathrm{geo}}w_T$ is a window of the stratum $M'(T\times S)$ of~$W'$.
By Step~1, transport along the reverse of $h_{\mathrm{clamp}}$ sends it to a window of $S\otimes_M T$ in~$W$ (\lk{section*.2486}{Proposition\nobreakspace 20.5.5\null \nobreakspace\textup{{\textup  {(iii)}}\null }}).
\end{proof}

The case of a zero-dimensional factor needs a comparison of two frames in one variable.

\begin{lemma}[Change of frame in one variable]
\label{lem:gnerve-frame-change-strata}
Let $d\geq0$, let $A,B\in\mathrm{GL}^{>0}(\FlagR{d},\R^d)$ be flag-positive frames, and let $U\in\PastR{d}_0$ satisfy $Z:=BU\in\Past_{\mathrm{alt}}^+(\R^d)$.
The path
\[
  A^{-1}Z=\Phi_A(Z)\;\simeq\;\Phi_B(Z)=U
\]
in $\PastR[+]{d}$ given by the contractible component of \lk{proposition.24.5.2}{Proposition\nobreakspace 24.5.2\null } transports the stratum $A^{-1}BR$ to~$R$, for every stratum~$R$ of~$U$.
\end{lemma}
\begin{proof}[prf:gnerve-frame-change-strata]
For $d=0$ the only stratum is the point, so let $d\geq1$.
By \lk{corollary.24.2.40}{Corollary\nobreakspace 24.2.40\null } for $\mathcal F=\{A,B\}$, there is a frame $F\in\mathrm{GL}^{>0}(\FlagR{d},\R^d)$ with $AF^{-1},BF^{-1}\in\mathrm{GL}_d^{>0}$.
The inverses $FA^{-1}$ and $FB^{-1}$ are products of elementary factors (\lk{corollary.24.2.22}{Corollary\nobreakspace 24.2.22\null }).
Their clamping homotopies $\id\Rightarrow FA^{-1}$ and $\id\Rightarrow FB^{-1}$ (\lk{corollary.24.2.31}{Corollary\nobreakspace 24.2.31\null }), followed by~$\Phi_F$, are homotopies $\Phi_F\Rightarrow\Phi_A$ and $\Phi_F\Rightarrow\Phi_B$.
They lie in the contractible component $\mathrm{Equiv}^{\mathrm{pos}}_d$, so their values at~$Z$ form a zigzag
\[
  A^{-1}Z\longleftarrow F^{-1}Z\longrightarrow B^{-1}Z=U
\]
that represents the path in the lemma.
The endpoint maps $A^{-1}F$ and $B^{-1}F$ of the two isotopies (\lk{lemma.24.2.30}{Lemma\nobreakspace 24.2.30\null }) send $F^{-1}BR$ to $A^{-1}BR$ and to~$R$.
The claim follows from \lk{section*.2486}{Proposition\nobreakspace 20.5.5\null \nobreakspace\textup{{\textup  {(iii)}}\null }}.
\end{proof}

\begin{proposition}[Cells and marked supports of geometric Gray products]
\label{prop:gnerve-gray-cells}
Let $a,b\geq0$, let $X\in\PastR{a}_0$ and $Y\in\PastR{b}_0$, and let $(A_1,A_2;A)$ be a flag-positive frame triple adapted to $(X,Y)$, with $M=M(A_1,A_2;A)$ (\lk{notation.24.5.9}{Notation\nobreakspace 24.5.9\null }, \lk{section*.2761}{Proposition\nobreakspace 24.2.38\null \nobreakspace\textup{{\textup  {(i)}}\null }}).
Then $W:=M(Y\times X)=A^{-1}(A_2 Y\times A_1 X)$ is a tame representative at stage $a+b$ of $S_a(X)\otimes^{\mathrm{geo}}S_b(Y)$, and its strata are the sets $S\otimes_M T$ for $S\in\pi_0\Str_i(X)$ and $T\in\pi_0\Str_j(Y)$.

The fixed-frame span of \lk{lemma.24.5.8}{Lemma\nobreakspace 24.5.8\null } at $(A_1X,A_2Y)$ gives an equivalence
\[
  \chi\colon S_{a+b}(W)\xrightarrow{\;\simeq\;}S_a(X)\otimes^{\mathrm{geo}}S_b(Y).
\]
Let
\[
  \kappa\colon\rho_{a+b}(\mol W)\xrightarrow{\;\simeq\;}\rho_a(\mol X)\otimes^{\mathrm{Cam}}\rho_b(\mol Y)
\]
be its realization (\lk{theorem.25.7.2}{Theorem\nobreakspace 25.7.2\null }, \lk{lemma.25.7.1}{Lemma\nobreakspace 25.7.1\null }).
If $e\in\Gen_i(\mol X)$ and $e'\in\Gen_j(\mol Y)$ correspond to $S$ and~$T$ (\lk{corollary.20.6.13}{Corollary\nobreakspace 20.6.13\null }), then $\kappa$ carries the $(i+j)$-generator of $\mol W$ corresponding to $S\otimes_M T$ to the generator $(e,e')$ of \lk{section*.416}{Theorem\nobreakspace 4.3.40\null \nobreakspace\textup{{\textup  {(i)}}\null }}.
Thus its cell and marked support are
\begin{equations*}[l'l]
  \text{cell:} & \bigl(\gamma(e)\otimes^{\mathrm{Cam}}\gamma(e')\bigr)\circ t_{i,j},\\
  \text{marked support:} & \Bigl(\Supp(e)\otimes^{\mathrm{Cam}}\Supp(e'),\,\bigl(s_e\otimes^{\mathrm{Cam}}s_{e'}\bigr)\circ t_{i,j}\Bigr)
\end{equations*}
(\lk{section*.425}{Theorem\nobreakspace 4.4.5\null \nobreakspace\textup{{\textup  {(iii)}}\null }}), where $(\Supp(e),s_e)$ and $(\Supp(e'),s_{e'})$ are the marked supports of the cells $\gamma(e)$ and $\gamma(e')$ (\lk{definition.1.3.1}{Definition\nobreakspace 1.3.1\null }).
\end{proposition}
\begin{proof}[prf:gnerve-gray-cells]
\emph{Step~1: strata of $W$.}
By \lk{corollary.24.5.10}{Corollary\nobreakspace 24.5.10\null }, $W$ is tame and $S_{a+b}(W)\simeq S_a(X)\otimes^{\mathrm{geo}}S_b(Y)$.
This product lies in $\PastR{\omega}$ (\lk{corollary.25.1.6}{Corollary\nobreakspace 25.1.6\null }).
The products $T\times S$ of strata are connected, so they are the strata of $Y\times X$ (\lk{notation.24.1.16}{Notation\nobreakspace 24.1.16\null }).
Since $M$ is a linear isomorphism, the strata of $W$ are the sets $S\otimes_M T=M(T\times S)$ for $S\in\pi_0\Str_i(X)$ and $T\in\pi_0\Str_j(Y)$, of codimension $i+j$.

\emph{Step~2: the product of two windows.}
Choose atomic windows $w_S\colon A_S\inertto X$ and $w_T\colon A_T\inertto Y$ that represent $e$ and~$e'$ (\lk{theorem.20.2.5}{Theorem\nobreakspace 20.2.5\null }).
We construct an inert arrow $f\colon L\inertto W$ in $\PastR[+]{a+b}$ with $(i+j)$-atomic source that carries the central stratum of~$L$ into $S\otimes_M T$, and an equivalence of arrows
\[
  \chi\circ S_{a+b}(f)\;\simeq\;S_a(w_S)\otimes^{\mathrm{geo}}S_b(w_T).
\]

Let $a,b\geq1$.
In the notation of \lk{lemma.25.7.8}{Lemma\nobreakspace 25.7.8\null }, let $L$ be the source of~$W_{S,T}$, and let $f$ be the composite of $W_{S,T}$ with the equivalences
\[
  M'(Y'\times X')\xrightarrow{\;M'(\zeta_2\times X')\;}M'(Y\times X')\xrightarrow{\;M'(Y\times\zeta_1)\;}M'(Y\times X)\xrightarrow{\;h_{\mathrm{clamp}}^{-1}\;}W .
\]
Then $f$ is inert with $(i+j)$-atomic source and carries the central stratum into $S\otimes_M T$ (\lk{section*.3047}{Lemma\nobreakspace 25.7.8\null \nobreakspace\textup{{\textup  {(i)}}\null }}, \lk{section*.3048}{Lemma\nobreakspace 25.7.8\null \nobreakspace\textup{{\textup  {(ii)}}\null }}).
The zigzags represent the target paths $\alpha_1|_{e_1}$ and $\alpha_2|_{e_1}$ (\lk{section*.3044}{Lemma\nobreakspace 25.7.7\null \nobreakspace\textup{{\textup  {(1)}}\null }}), and the input loops of $h_{\mathrm{clamp}}$ are nullhomotopic.
So $\chi\circ S_{a+b}(f)$ is the product of the two windows.

Let $a=0$.
Then $X=\GlobeR{0}{0}$, $w_S$ is its identity, $W=A^{-1}(A_2Y)$, and $S\otimes_M T=A^{-1}(A_2T)$.
Since the product with $\GlobeR{0}{0}$ is strictly the identity of $\Past_{\mathrm{alt}}^+(\R^b)$ (\lk{section*.2748}{Proposition\nobreakspace 24.2.27\null \nobreakspace\textup{{\textup  {(ii)}}\null }}), the composite of $\chi$ with the left unitor $\GlobeR{0}{0}\otimes^{\mathrm{geo}}S_b(Y)\simeq S_b(Y)$ is the comparison $A^{-1}(A_2Y)\simeq Y$ of \lk{lemma.25.7.9}{Lemma\nobreakspace 25.7.9\null }.
By this lemma it transports $S\otimes_M T$ to~$T$.
So we may take for~$f$ the composite of $w_T$ with the inverse of this comparison.
The case $b=0$ is the same, with the right unitor and the frame~$A_1$.

\emph{Step~3: the generator.}
Write $C(U)=\rho_d(\mol U)$ for $U\in\PastR[+]{d}$.
Realizing the equivalence of Step~2 gives a commutative square
\[
  \dg{210}{195.21587pt}{27.27046pt}{27.27046pt}
\]
whose right vertical map is inert by \lk{section*.417}{Theorem\nobreakspace 4.3.40\null \nobreakspace\textup{{\textup  {(ii)}}\null }}.
Let $g\in\Gen_i(C(A_S))$ and $g'\in\Gen_j(C(A_T))$ be the generators of the central strata.
They map to $e$ and~$e'$ under the two windows (\lk{proposition.20.6.2}{Proposition\nobreakspace 20.6.2\null }, \lk{corollary.20.6.13}{Corollary\nobreakspace 20.6.13\null }), so the right vertical map carries $(g,g')$ to $(e,e')$ (\lk{section*.416}{Theorem\nobreakspace 4.3.40\null \nobreakspace\textup{{\textup  {(i)}}\null }}).

The space $\Gen_{i+j}(C(L))$ is contractible, because $L$ is $(i+j)$-atomic (\lk{lemma.20.6.1}{Lemma\nobreakspace 20.6.1\null }, \lk{corollary.20.6.13}{Corollary\nobreakspace 20.6.13\null }).
Hence the upper equivalence carries its generator to $(g,g')$.
By Step~2 and the naturality of \lk{corollary.20.6.13}{Corollary\nobreakspace 20.6.13\null }, $C(f)$ carries the same generator to the one corresponding to $S\otimes_M T$.
So $\kappa$ carries the generator of $S\otimes_M T$ to $(e,e')$, and its cell and marked support are those of \lk{section*.425}{Theorem\nobreakspace 4.4.5\null \nobreakspace\textup{{\textup  {(iii)}}\null }}.
\end{proof}

\endgroup 

\appendix
\begingroup 
\nn{}

\chapter{Literature anchors}\label{app:literature-anchors}

This appendix collects the literature results used by the chapters, with their source locators.
The statements use the notation of the manuscript.
When the book needs a form that the source does not state, a proof follows the statement.

\section{Infinity-categories}\label{sec:anchor-infty-categories}

Colimits, Kan extensions, cofinality, and straightening supply the presheaf calculations in the occurrence and completion chapters.

\begin{lemma}[Left-anodyne lifting for left fibrations {\cite[{Proposition~4.2.5.4, \href{https://kerodon.net/tag/0154}{Tag\nobreakspace 0154}}]{Lur18}}]
\label{src:actnec-lur09-left-anodyne-lifting}
For every left fibration $q\colon\cE\to\cB$ in $\CatInf$ and every left anodyne inclusion $A\hookrightarrow B$ of simplicial sets (in particular $\{0\}\hookrightarrow\Delta^1$ and $\Lambda_0^2\hookrightarrow\Delta^2$), the induced functor
\[
  \Fun(B,\cE)\xrightarrow{\ \simeq\ }\Fun(A,\cE)\mathop{\times}_{\Fun(A,\cB)}\Fun(B,\cB)
\]
is an equivalence in $\CatInf$ \cite[{Proposition~4.2.5.4, \href{https://kerodon.net/tag/0154}{Tag\nobreakspace 0154}}]{Lur18}.
\end{lemma}

\begin{proposition}[Straightening for right fibrations {\cite[{Theorem~2.2.1.2}]{Lur09}, \cite[{Proposition~5.1.1.1}]{Lur09}}]
\label{src:unival-lur09-straightening}
For every small $\infty$-category $\mathcal B$, unstraightening and straightening define mutually inverse equivalences of $\infty$-categories
\[
  \mathrm{Un}\colon\PSh(\mathcal B)\;\rightleftarrows\;\mathrm{RFib}(\mathcal B)\colon\mathrm{St}.
\]
We write $\int F:=\mathrm{Un}(F)\to\mathcal B$ for the right fibration classifying $F\in\PSh(\mathcal B)$.
\end{proposition}

\begin{proposition}[Quillen's Theorem A for $\infty$-categories {\cite[{Theorem~7.2.3.1, \href{https://kerodon.net/tag/02NY}{Tag\nobreakspace 02NY}}]{Lur18}}]
\label{src:unival-lur09-cofinality}
Let $f\colon\mathcal A\to\mathcal B$ be a functor between $\infty$-categories.
\begin{enumerate}[label=\textup{(\roman*)}]
  \item\ilb{item:unival-lur09-cofinality-final}
    $f$ is final if and only if, for every object $b\in\mathcal B$, the comma $\infty$-category $\mathcal A\times_{\mathcal B}\mathcal B_{b/}$ is weakly contractible.
  \item\ilb{item:unival-lur09-cofinality-initial}
    Dually, $f$ is initial if and only if, for every object $b\in\mathcal B$, the comma $\infty$-category $(f\downarrow b):=\mathcal A\times_{\mathcal B}\mathcal B_{/b}$ has contractible groupoid completion $\abs{(f\downarrow b)}\simeq\ast$.
\end{enumerate}
\end{proposition}

\begin{proposition}[{Density and universal property of presheaves (\cite[{Theorem~8.4.2.1, \href{https://kerodon.net/tag/03W2}{Tag\nobreakspace 03W2}}]{Lur18}, \cite[{Theorem~8.4.0.3, \href{https://kerodon.net/tag/03W9}{Tag\nobreakspace 03W9}}]{Lur18})}]
\label{src:unival-lur09-presheaf-colimits}
Let $\mathcal B$ be an essentially small $\infty$-category with Yoneda embedding $\yo\colon\mathcal B\hookrightarrow\PSh(\mathcal B)$.
\begin{enumerate}[label=\textup{(\roman*)}]
  \item\ilb{item:unival-lur09-presheaf-colimits-density}
    Every presheaf $X\in\PSh(\mathcal B)$ is the colimit of representables over its $\infty$-category of elements $\mathcal B\times_{\PSh(\mathcal B)}\PSh(\mathcal B)_{/X}$ (\cite[{Theorem~8.4.2.1, \href{https://kerodon.net/tag/03W2}{Tag\nobreakspace 03W2}}]{Lur18}, \cite[{Remark~8.4.1.20, \href{https://kerodon.net/tag/03VV}{Tag\nobreakspace 03VV}}]{Lur18}).
    In particular, every simplicial space $X\in s\Spa$ is the colimit of the representables $\Delta^m$ over its $\infty$-category of simplices.
  \item\ilb{item:unival-lur09-presheaf-colimits-universal}
    For every cocomplete $\infty$-category $\mathcal C$, precomposition with $\yo$ induces an equivalence
    \[
      \Fun^L\bigl(\PSh(\mathcal B),\mathcal C\bigr)\xrightarrow{\ \simeq\ }\Fun(\mathcal B,\mathcal C),
    \]
    where $\Fun^L(\PSh(\mathcal B),\mathcal C)\hookrightarrow\Fun(\PSh(\mathcal B),\mathcal C)$ is the full subcategory of functors preserving small colimits (\cite[{Definition~8.4.0.1, \href{https://kerodon.net/tag/04B8}{Tag\nobreakspace 04B8}}]{Lur18}, \cite[{Theorem~8.4.0.3, \href{https://kerodon.net/tag/03W9}{Tag\nobreakspace 03W9}}]{Lur18}).
\end{enumerate}
\end{proposition}

\begin{proposition}[{Filtered $\infty$-categories are weakly contractible (\cite[{Proposition~9.1.1.17, \href{https://kerodon.net/tag/02PH}{Tag\nobreakspace 02PH}}]{Lur18})}]
\label{src:cmod-filtered-nerve-contractible}
Every filtered $\infty$-category is weakly contractible \cite[{Proposition~9.1.1.17, \href{https://kerodon.net/tag/02PH}{Tag\nobreakspace 02PH}}]{Lur18}.
In particular, the nerve of every nonempty filtered poset is weakly contractible.
\end{proposition}

\begin{proposition}[{Objectwise detection of equivalences in functor $\infty$-categories (\cite[{Theorem~5.2.1.1, \href{https://kerodon.net/tag/01VG}{Tag\nobreakspace 01VG}}]{Lur18})}]
\label{src:emod-objectwise-equivalences}
Let $\mathcal E$ be an $\infty$-category and let $K$ be a simplicial set.
Applying \cite[{Theorem~5.2.1.1, \href{https://kerodon.net/tag/01VG}{Tag\nobreakspace 01VG}}]{Lur18} to the Cartesian fibration $\mathcal E\to\Delta^0$ (whose Cartesian edges are the equivalences in $\mathcal E$), a natural transformation in $\Fun(K,\mathcal E)$ is an equivalence if and only if its component at every vertex of $K$ is an equivalence in $\mathcal E$.
\end{proposition}

\begin{proposition}[{Colimits over pushouts of simplicial sets (\cite[{Proposition~7.5.8.12, \href{https://kerodon.net/tag/03DB}{Tag\nobreakspace 03DB}}]{Lur18}, \cite[{Corollary~7.5.8.5, \href{https://kerodon.net/tag/03D3}{Tag\nobreakspace 03D3}}]{Lur18}, \cite[{Example~4.5.5.12, \href{https://kerodon.net/tag/01FJ}{Tag\nobreakspace 01FJ}}]{Lur18})}]
\label{src:mocc-pushout-colimits}
If a small simplicial set is a pushout $K=K'\amalg_{L'}L$ along a monomorphism $L'\mono L$, then for every diagram $F\colon K\to\cB$ into a cocomplete $\infty$-category $\cB$, the map from the pushout of colimits to $\colim_K F$ induced by the structure maps $K'\to K$ and $L\to K$ of the pushout is an equivalence,
\[
  \colim_{K'}F\mathop{\amalg}_{\colim_{L'}F}\colim_L F\xrightarrow{\ \simeq\ }\colim_K F.
\]
\end{proposition}

\begin{proposition}[{Left Kan extensions along full poset inclusions (\cite[{Corollary~7.3.6.15, \href{https://kerodon.net/tag/030S}{Tag\nobreakspace 030S}}]{Lur18})}]
\label{src:mocc-poset-kan-extensions}
For a full inclusion of finite posets $Z\hookrightarrow T$ and a cocomplete $\infty$-category $\cB$, restriction gives an equivalence from the full subcategory of $\Fun(T,\cB)$ spanned by left Kan extensions from $Z$ to $\Fun(Z,\cB)$.
\end{proposition}

\begin{proposition}[{Colimits via unstraightening, \cite[{Proposition~7.4.3.1, \href{https://kerodon.net/tag/02VE}{Tag\nobreakspace 02VE}}]{Lur18}}]
\label{src:cdict-colimit-unstraightening}
\begin{enumerate}[label=\textup{(\roman*)}]
  \item\ilb{item:cdict-colimit-unstraightening-left}
    Let $K$ be a small simplicial set, and let $p\colon K\to\Spa$ classify a left fibration $\widetilde K\to K$.
    Then $\colim_K p\simeq\abs{\widetilde K}$ in $\Spa$, naturally in $p$, where $\abs{\widetilde K}$ is the homotopy type of the simplicial set $\widetilde K$.
  \item\ilb{item:cdict-colimit-unstraightening-right}
    Dually, let $\mathcal C$ be a small $\infty$-category, and let $\mathcal R\to\mathcal C$ be the right fibration classifying $W\colon\mathcal C^{\op}\to\Spa$ (\lk{proposition.A.1.2}{Proposition\nobreakspace A.1.2\null }).
    Then $\abs{\mathcal R}\simeq\colim_{\mathcal C^{\op}}W$, naturally in $W$.
\end{enumerate}
\end{proposition}
\begin{proof}[prf:cdict-colimit-unstraightening]
Let $S$ be an arbitrary small simplicial set.
Endow $(\sSet)_{/S}$ with the contravariant model structure (\cite[{Proposition~2.1.4.7 and Remark~2.1.4.12}]{Lur09}).
By \cite[{Proposition~2.1.4.8 and Remark~2.1.4.12}]{Lur09}, this is a simplicial model category in which every object is cofibrant and tensoring by $T\in\sSet$ is given by $X\otimes T=(X\times T\to S)$.
Its fibrant objects are the right fibrations over $S$ (\cite[{Corollary~2.2.3.12}]{Lur09}); write $\mathrm{RFib}(S):=\mathrm{N}((\sSet)_{/S}^\circ)$.
By \cite[{Proposition~5.1.1.1}]{Lur09}, straightening and unstraightening yield an equivalence of $\infty$-categories $\mathrm{Un}\colon\PSh(S)\xrightarrow{\simeq}\mathrm{RFib}(S)$.

For $S=\Delta^0$, the contravariant model structure on $(\sSet)_{/\Delta^0}=\sSet$ has the same cofibrations, fibrant objects, and simplicial mapping spaces as the Kan--Quillen model structure.
Since weak equivalences in a simplicial model category with all objects cofibrant are detected by $\pi_0\Map(-,T)$ for fibrant $T$, the two model structures coincide and $\mathrm{RFib}(\Delta^0)=\mathrm{N}(\sSet^\circ)=\Spa$.
Consider the unique map $q\colon S\to\Delta^0$, with forgetful functor $q_!\colon(\sSet)_{/S}\to\sSet$ and pullback $q^*\colon\sSet\to(\sSet)_{/S}$ sending $T\mapsto(S\times T\to S)$.
By \cite[{Proposition~2.1.4.10 and Remark~2.1.4.12}]{Lur09}, $q_!\dashv q^*$ is a Quillen adjunction, and it is simplicial because $\Map_{(\sSet)_{/S}}(X,S\times T)\cong\Map_{\sSet}(X,T)$ naturally in $X\in(\sSet)_{/S}$ and $T\in\sSet$.
Because every object of $(\sSet)_{/S}$ is cofibrant and $q^*$ sends Kan complexes to right fibrations over $S$, \cite[{Proposition~5.2.4.6}]{Lur09} yields an adjunction of $\infty$-categories $\mathbf{L}q_!\dashv\mathrm{N}(q^*)\colon\mathrm{RFib}(S)\rightleftarrows\Spa$.
For every right fibration $\mathcal R\to S$ and every Kan complex $T\in\Spa$, we have natural equivalences
\[
  \Map_{\Spa}\bigl(\mathbf{L}q_!(\mathcal R),T\bigr)
  \;\simeq\;
  \Map_{(\sSet)_{/S}}(\mathcal R,S\times T)
  \;\cong\;
  \Map_{\sSet}(\mathcal R,T)
  \;\simeq\;
  \Map_{\Spa}(\abs{\mathcal R},T),
\]
so $\mathbf{L}q_!(\mathcal R)\simeq\abs{\mathcal R}$ in $\Spa$, naturally in $\mathcal R\in\mathrm{RFib}(S)$.

Since $S=(S\xrightarrow{\id}S)$ is cofibrant in the simplicial model category $(\sSet)_{/S}$, the tensoring functor $q^*=S\otimes(-)\colon\sSet\to(\sSet)_{/S}$ is also a simplicial left Quillen functor with right adjoint $\Map_{(\sSet)_{/S}}(S,-)$.
By \cite[{Proposition~5.2.4.6}]{Lur09}, $\mathrm{N}(q^*)\colon\Spa\to\mathrm{RFib}(S)$ admits a right adjoint and hence preserves small colimits (\cite[{Corollary~7.1.4.28, \href{https://kerodon.net/tag/02KE}{Tag\nobreakspace 02KE}}]{Lur18}).
Likewise, $\const\colon\Spa\to\PSh(S)$ preserves small colimits because colimits in $\PSh(S)$ are computed objectwise (\cite[{Proposition~7.1.8.2, \href{https://kerodon.net/tag/05QG}{Tag\nobreakspace 05QG}}]{Lur18}), and $\mathrm{Un}\colon\PSh(S)\xrightarrow{\simeq}\mathrm{RFib}(S)$ is an equivalence.
Both $\mathrm{Un}\circ\const$ and $\mathrm{N}(q^*)$ are therefore small-colimit-preserving functors $\Spa\to\mathrm{RFib}(S)$ carrying $\ast$ to the terminal object $(S\xrightarrow{\id}S)$.
Because $\mathrm{RFib}(S)\simeq\PSh(S)$ admits small colimits, \cite[{Theorem~8.4.4.1, \href{https://kerodon.net/tag/06YE}{Tag\nobreakspace 06YE}}]{Lur18} yields a natural equivalence $\mathrm{Un}\circ\const\simeq\mathrm{N}(q^*)$.
Since $\colim_{S^{\op}}\dashv\const$ and $\mathbf{L}q_!\dashv\mathrm{N}(q^*)$, uniqueness of left adjoints gives equivalences
\[
  \colim_{S^{\op}}W
  \;\simeq\;
  \mathbf{L}q_!\bigl(\mathrm{Un}(W)\bigr)
  \;\simeq\;
  \abs{\mathcal R}
\]
in $\Spa$, natural in $W\in\PSh(S)$ with unstraightening $\mathcal R=\mathrm{Un}(W)\to S$.

Taking $S=\mathcal C$ for a small $\infty$-category $\mathcal C$ proves~\lk{section*.3057}{\textup{{\textup  {(ii)}}\null }}.
For~\lk{section*.3056}{\textup{{\textup  {(i)}}\null }}, take $S=K^{\op}$; a functor $p\colon K\to\Spa$ is an object of $\PSh(K^{\op})$ whose unstraightening $\mathrm{Un}(p)\in\mathrm{RFib}(K^{\op})$ is the opposite right fibration $\widetilde K^{\op}\to K^{\op}$ of the left fibration $\widetilde K\to K$ classified by $p$, so $\colim_K p\simeq\abs{\widetilde K^{\op}}$ naturally in $p\in\Fun(K,\Spa)$.
The opposite-simplicial-set involution $(-)^{\op}\colon\sSet\to\sSet$ preserves the generating cofibrations $\partial\Delta^m\mono\Delta^m$ and the generating trivial cofibrations $\Lambda^m_r\mono\Delta^m$, hence is an automorphism of the Kan--Quillen model category $\sSet$.
It therefore descends to a small-colimit-preserving autoequivalence $\mathrm{op}\colon\Spa\xrightarrow{\simeq}\Spa$ with $\mathrm{op}(\ast)\simeq\ast$, so $\mathrm{op}\simeq\id_{\Spa}$ by \cite[{Theorem~8.4.4.1, \href{https://kerodon.net/tag/06YE}{Tag\nobreakspace 06YE}}]{Lur18}.
Composing yields $\abs{\widetilde K}\simeq\mathrm{op}(\abs{\widetilde K^{\op}})\simeq\abs{\widetilde K^{\op}}\simeq\colim_K p$ naturally in $p$, proving~\lk{section*.3056}{\textup{{\textup  {(i)}}\null }}.
\end{proof}

\begin{proposition}[{Initial-vertex tests for maps of Segal spaces, \cite[{duals of Lemmas~2.4 and~2.6}]{HK26}}]
\label{src:mocc-hk26-initial-vertex}
Let $p\colon X\to Y$ be a map of Segal spaces.
The square of $p$ on the initial-vertex inclusion $[0]\hookrightarrow[1]$ is cartesian if and only if the square of $p$ on the initial-vertex inclusion $[0]\hookrightarrow[m]$ is cartesian for every $m\geq0$ \cite[{duals of Lemmas~2.4 and~2.6}]{HK26}.
\end{proposition}

\section{Factorization systems and staircases}\label{sec:anchor-factorization}

The active--inert factorization of cells uses orthogonality.
The occurrence staircase uses the factorization double category.

\begin{proposition}[{Squares form a factorization double $\infty$-category (\cite[{Lemma~3.4}]{Jur26})}]
\label{src:mocc-jur26-squares}
For every $(\cC,L,R)\in\CatInf^{\mathrm{OFS}}$ (\lk{notation.7.1.36}{Notation\nobreakspace 7.1.36\null }), the double $\infty$-category of squares $\operatorname{Sq}(\cC,L,R)$ (\lk{definition.7.1.38}{Definition\nobreakspace 7.1.38\null }) lies in $\mathsf{DblCat}^{\mathrm{OF}}_\infty$ (\lk{definition.7.1.37}{Definition\nobreakspace 7.1.37\null }) \cite[{Lemma~3.4}]{Jur26}.
\end{proposition}

\begin{proposition}[{Staircases carry an orthogonal factorization system (\cite[{Proposition~3.13 and Construction~3.14}]{Jur26})}]
\label{src:mocc-jur26-staircase-ofs}
For every $D\in\mathsf{DblCat}^{\mathrm{OF}}_\infty$ (\lk{definition.7.1.37}{Definition\nobreakspace 7.1.37\null }), the staircase $\Stair(D)$ (\lk{construction.7.1.33}{Construction\nobreakspace 7.1.33\null }) is a complete Segal space with
\[
  \Stair(D)_0\;\simeq\;D[0,0],
  \qquad
  \Stair(D)_1\;\simeq\;D[1,0]\mathop{\times}_{D[0,0]}D[0,1],
\]
whose wide monomorphisms $D[\bullet,0]\to\Stair(D)$ and $D[0,\bullet]\to\Stair(D)$ are the left and right classes of an orthogonal factorization system on $\Stair(D)$.
\end{proposition}
\begin{proof}[prf:mocc-jur26-staircase-ofs]
Write $X=\Stair(D)$, $O=D[0,0]$, $L=D[\bullet,0]$, and $R=D[0,\bullet]$.
A vertex of $\mathrm{St}_k$ (\lk{construction.7.1.33}{Construction\nobreakspace 7.1.33\null }) is a pair $(s,t)$ with $0\leq s\leq t\leq k$, where $t$ is its horizontal and $s$ its vertical coordinate.

\emph{Step~1: $X$ is a Segal space with the stated objects and arrows.}
The bisimplicial set $\mathrm{St}_0$ is a point, and $\mathrm{St}_1$ is the horizontal edge $(0,0)\to(0,1)$ glued to the vertical edge $(0,1)\to(1,1)$ at their common vertex.
Evaluation gives $X_0\simeq O$ and $X_1\simeq L_1\times_OR_1$.
The Segal maps of $X$ are equivalences by \lk{section*.679}{Definition\nobreakspace 7.1.37\null \nobreakspace\textup{{\textup  {(2)}}\null }} and \cite[{Lemma~3.12}]{Jur26}.

\emph{Step~2: $X_1$ is the space of composites of an arrow of $L$ with an arrow of $R$.}
The projections $(s,t)\mapsto t$ and $(s,t)\mapsto s$ induce simplicial maps $L\to X$ and $R\to X$.
They are the identity on $O$, and on arrows they are
\[
  L_1\simeq L_1\mathop{\times}_OO\xrightarrow{\ \id\times s_0\ }X_1,
  \qquad
  R_1\simeq O\mathop{\times}_OR_1\xrightarrow{\ s_0\times\id\ }X_1.
\]
Because $L$ and $R$ are complete (\lk{section*.678}{Definition\nobreakspace 7.1.37\null \nobreakspace\textup{{\textup  {(1)}}\null }}), the degeneracies $O\to L_1$ and $O\to R_1$ are equivalences onto the unions of components of equivalences (\lk{proposition.A.3.9}{Proposition\nobreakspace A.3.9\null }).
Hence both maps are monomorphisms, and the Segal maps make $L\to X$ and $R\to X$ wide monomorphisms.
An arrow $(l,r)\in X_1$ lies in $L$ if and only if $r$ is an equivalence of $R$, and it lies in $R$ if and only if $l$ is an equivalence of $L$.
In particular, $s_0\colon O\to X_1$ is a monomorphism with image $L_1\cap R_1$.

The map $\mathrm{St}_2\to\mathrm{St}_1$ given by $(s,t)\mapsto(\max(s-1,0),\min(t,1))$ sends $(l,r)\in X_1$ to a $2$-simplex of $X$.
Its faces on $01$ and $12$ are the images of $l\in L_1$ and $r\in R_1$, and its face on $02$ is $(l,r)$.
Hence the composition map
\begin{equation}\label{eq:mocc-staircase-restricted-composition}
  L_1\mathop{\times}_OR_1\longrightarrow X_1,
  \qquad
  (l,r)\longmapsto r\circ l,
\end{equation}
is an equivalence.

\emph{Step~3: $X$ is complete.}
By Step~2 and \cite[{Remark~2.2}]{Jur26}, it suffices to show that every equivalence of $X$ lies in the image of $s_0$.
We compute in the homotopy category of $X$.
Let $l\in L$ and $r\in R$ with $rl=1$.
Then $(l,r)$ lies in the image of $s_0$, so $l$ and $r$ are equivalences of $L$ and $R$, and each of them lies in both $L$ and $R$.

By~\lk{equation.A.1}{Equation\nobreakspace A.1\null }, every equivalence of $X$ is a composite $gf$ with $f\in L$ and $g\in R$.
Let $k$ be its inverse, and write $kg=rl$ and $fk=r'l'$ with $l,l'\in L$ and $r,r'\in R$.
Then
\[
  r(lf)=kgf=1,
  \qquad
  (gr')l'=gfk=1.
\]
Hence $r\in L$ and $l'\in R$, so $kg\in L$ and $fk\in R$.
The arrow $e=f(kg)=(fk)g$ therefore lies in $L\cap R$ and is an equivalence.
Since $kgf=1$, it is idempotent, and so $e=1$.
Thus $kg$ is an inverse of $f$ in $L$, and $fk$ is an inverse of $g$ in $R$.
Hence $gf=(f,g)$ lies in the image of $s_0$.

\emph{Step~4: $(L,R)$ is an orthogonal factorization system.}
By Step~3, $L$ and $R$ contain every equivalence of $X$.
Since~\lk{equation.A.1}{Equation\nobreakspace A.1\null } is an equivalence, the assertion follows from \cite[{Proposition~2.15}]{Jur26}.
\end{proof}

\begin{proposition}[{Staircase recognition of orthogonal factorization systems (\cite[{Theorem~3.19}]{Jur26})}]
\label{src:mocc-jur26-staircase-recognition}
The functors $\operatorname{Sq}$ (\lk{definition.7.1.38}{Definition\nobreakspace 7.1.38\null }, \lk{proposition.A.2.1}{Proposition\nobreakspace A.2.1\null }) and $\Stair$ (\lk{construction.7.1.33}{Construction\nobreakspace 7.1.33\null }, \lk{proposition.A.2.2}{Proposition\nobreakspace A.2.2\null }),
\[
  \operatorname{Sq}\colon\CatInf^{\mathrm{OFS}}\;\rightleftarrows\;\mathsf{DblCat}^{\mathrm{OF}}_\infty\colon\Stair,
\]
are mutually inverse equivalences \cite[{Theorem~3.19}]{Jur26} by the natural equivalences
\[
  D\xrightarrow{\ \simeq\ }\operatorname{Sq}(\Stair(D)),
  \qquad
  (\cC,L,R)\xrightarrow{\ \simeq\ }\Stair(\operatorname{Sq}(\cC,L,R))
\]
of \cite[{Proposition~3.16}]{Jur26} and \cite[{Proposition~3.18}]{Jur26}.
The first of these is the unit of the adjunction $\Stair\dashv\operatorname{Sq}$.
\end{proposition}

\begin{proposition}[{Surjective--faithful factorization systems \cite[{Theorem~5.3.7(1)}]{LMGR+24}}]
\label{src:unival-lmgr24-surjective-faithful}
For every $n\geq0$ and every $m\geq-2$, the $m$-surjective and the $m$-faithful functors in the sense of \cite[{Definition~5.3.1}]{LMGR+24} form a factorization system on $\Catn{n}$ (\lk{definition.1.2.1}{Definition\nobreakspace 1.2.1\null }).
\end{proposition}

\section{Models of \texorpdfstring{$(\infty,n)$}{(infinity,n)}-categories}\label{sec:anchor-models}

Complete Segal spaces supply the attachment calculus.
$\Theta_n$-spaces supply the comparison with the molecular nerve.
Reduced complete $n$-fold Segal spaces form a theory of $(\infty,n)$-categories (\lk{theorem.A.3.6}{Theorem\nobreakspace A.3.6\null }).
The proof compares them with the complete Segal presheaves on $\Theta_n$, which contain the representables of all globular sums.
The Flagged--Segal Equivalence is proved in \lk{chapter.5}{Chapter\nobreakspace 5\null } (\lk{theorem.5.3.28}{Theorem\nobreakspace 5.3.28\null }).

\begin{notation}[Complete Segal presheaves on $\Theta_n$]
\label{not:cells-theta-completeness-tests}
Let $n\geq0$, with $\Theta_n$ as in \lk{notation.1.1.12}{Notation\nobreakspace 1.1.12\null } and $\Seg(\Theta_n)$ as in \lk{definition.5.3.1}{Definition\nobreakspace 5.3.1\null }.
\begin{enumerate}[label=\textup{(\arabic*)}]
  \item\ilb{item:cells-theta-completeness-tests-nerve}
    The \emph{discrete nerve} of a strict $n$-category $A$ is the presheaf $\widehat A\in\PSh(\Theta_n)$ with $\widehat A(T)=\Hom(T,A)$, the set of strict functors $T\to A$.
  \item\ilb{item:cells-theta-completeness-tests-suspension}
    For $n\geq1$, the \emph{suspension} of $F\in\PSh(\Theta_{n-1})$ is Rezk's presheaf $\tilde\Sigma F=V[1](F)\in\PSh(\Theta_n)$ \cite[{\S4.4}]{Rez10}, with values
    \[
      (\tilde\Sigma F)([p];u_1,\ldots,u_p)=\{0,1\}\amalg\coprod_{r=1}^pF(u_r).
    \]
  \item\ilb{item:cells-theta-completeness-tests-maps}
    For $n\geq1$, let $\pi\colon\Theta_n\to\Delta$ be the functor $([p];u_1,\ldots,u_p)\mapsto[p]$.
    The \emph{completeness maps} of $\Theta_n$ are the maps $\tilde\Sigma^s\pi^*(\mathrm NJ\to\Delta^0)$ for $0\leq s<n$, with $\pi\colon\Theta_{n-s}\to\Delta$ and $\mathrm NJ$ as in \lk{notation.2.2.1}{Notation\nobreakspace 2.2.1\null }.
  \item\ilb{item:cells-theta-completeness-tests-local}
    Write $\Seg^{\mathrm{cpl}}(\Theta_n)\subseteq\Seg(\Theta_n)$ for the full subcategory of presheaves that are local for the completeness maps.
    A map $F\to G$ in $\PSh(\Theta_n)$ is a \emph{complete Segal equivalence} if $\Map(G,Z)\to\Map(F,Z)$ is an equivalence for every $Z\in\Seg^{\mathrm{cpl}}(\Theta_n)$.
\end{enumerate}
\end{notation}

\begin{lemma}[Discrete nerves on $\Theta_n$]
\label{lem:cells-theta-strict-nerve}
Let $n\geq0$, with the notation of \lk{notation.A.3.1}{Notation\nobreakspace A.3.1\null }.
\begin{enumerate}[label=\textup{(\roman*)}]
  \item\ilb{item:cells-theta-strict-nerve-rezk}
    The objects of $\Seg^{\mathrm{cpl}}(\Theta_n)$ are the complete Segal $\Theta_n$-spaces of \cite[{\S11.6}]{Rez10}.
  \item\ilb{item:cells-theta-strict-nerve-gaunt}
    The functor $A\mapsto\widehat A$ is fully faithful with values in $\Seg(\Theta_n)$, and $\widehat A\in\Seg^{\mathrm{cpl}}(\Theta_n)$ if and only if $A$ is gaunt.
  \item\ilb{item:cells-theta-strict-nerve-grid}
    There is an isomorphism $\delta_n^*\widehat A\cong\nu(A)$, natural in the strict $n$-category $A$ (\lk{construction.5.3.2}{Construction\nobreakspace 5.3.2\null }, \lk{definition.1.1.15}{Definition\nobreakspace 1.1.15\null }).
  \item\ilb{item:cells-theta-strict-nerve-suspension}
    For $n\geq1$, there is an isomorphism $\tilde\Sigma\widehat B\cong\widehat{\Sigma B}$, natural in the strict $(n-1)$-category $B$ (\lk{notation.1.1.10}{Notation\nobreakspace 1.1.10\null }).
\end{enumerate}
\end{lemma}
\begin{proof}[prf:cells-theta-strict-nerve]
\emph{Assertion~\lk{section*.3064}{\textup{{\textup  {(i)}}\null }}.}
Rezk's presentation consists of the completeness maps and of the spine maps
\[
  \yo(\Sigma^{s+1}u_1)\mathop{\amalg}_{\yo(c_s)}\cdots\mathop{\amalg}_{\yo(c_s)}\yo(\Sigma^{s+1}u_m)
  \longrightarrow\yo\bigl(\Sigma^s([m];u_1,\ldots,u_m)\bigr)
  \qquad(0\leq s<n,\ m\geq2)
\]
\cite[{\S11.6}]{Rez10}.
By iterated pullbacks, a presheaf is local for the spine maps if and only if it is local for the binary-partition maps of \lk{definition.5.3.1}{Definition\nobreakspace 5.3.1\null }.

\emph{Assertion~\lk{section*.3065}{\textup{{\textup  {(ii)}}\null }}.}
This is \cite[{\S11.2 and Propositions~11.22--11.24}]{Rez10}, where gaunt strict $n$-categories are called rigid.

\emph{Assertion~\lk{section*.3066}{\textup{{\textup  {(iii)}}\null }}.}
Let $T=([m];u_1,\ldots,u_m)$ with $n\geq1$.
Since $T=\Sigma u_1\amalg_{c_0}\cdots\amalg_{c_0}\Sigma u_m$ (\lk{proposition.A.3.15}{Proposition\nobreakspace A.3.15\null }), a strict functor $T\to A$ consists of objects $x_0,\ldots,x_m$ of $A$ and strict functors $u_j\to\Hom_A(x_{j-1},x_j)$.
Hence
\begin{equation}\label{eq:cells-theta-strict-nerve}
  \widehat A(T)\cong\coprod_{x_0,\ldots,x_m\in\ob(A)}\ \prod_{j=1}^m\widehat{\Hom_A(x_{j-1},x_j)}(u_j),
\end{equation}
where the operators of the outer ordinal act by composition and units.
For $T=\delta_n([m],\mathbf k)$, this is the recursion of \lk{definition.1.1.15}{Definition\nobreakspace 1.1.15\null }, so the assertion follows by induction on $n$.

\emph{Assertion~\lk{section*.3067}{\textup{{\textup  {(iv)}}\null }}.}
Let $A=\Sigma B$ in~\lk{equation.A.2}{Equation\nobreakspace A.2\null }.
A sequence $x_0,\ldots,x_m$ contributes to the coproduct only if it is weakly increasing.
The two constant sequences contribute one element each, and the sequence that increases at $r$ contributes $\widehat B(u_r)$.
\end{proof}

\begin{lemma}[Completeness on the grid]
\label{lem:cells-theta-grid-completeness}
Let $n\geq0$, with the notation of \lk{notation.A.3.1}{Notation\nobreakspace A.3.1\null }.
\begin{enumerate}[label=\textup{(\roman*)}]
  \item\ilb{item:cells-theta-grid-completeness-rows}
    A presheaf $Z\in\Seg(\Theta_n)$ lies in $\Seg^{\mathrm{cpl}}(\Theta_n)$ if and only if for every $0\leq s<n$, the Segal space $W_m=Z(\Sigma^s[m])$ is complete.
    A Segal space $W$ is complete if and only if the edges $\{0,2\}$ and $\{1,3\}$ of $[3]$ and the degeneracies of $W$ induce an equivalence
    \begin{equation}\label{eq:cells-theta-two-edge}
      W_0\xrightarrow{\ \simeq\ }W_3\mathop{\times}_{W_1\times W_1}(W_0\times W_0).
    \end{equation}
  \item\ilb{item:cells-theta-grid-completeness-grid}
    The category $\Seg^{\mathrm{cpl}}(\Theta_n)$ and the category of reduced complete $n$-fold Segal spaces (\lk{definition.1.1.13}{Definition\nobreakspace 1.1.13\null }) are accessible localizations of $\PSh(\Theta_n)$ and $\PSh(\Delta^{\times n})$, and $\delta_n^*$ restricts to an equivalence from the first to the second.
  \item\ilb{item:cells-theta-grid-completeness-detect}
    A map $F\to G$ in $\PSh(\Theta_n)$ is a complete Segal equivalence if and only if $\Map(\delta_n^*G,X)\to\Map(\delta_n^*F,X)$ is an equivalence for every reduced complete $n$-fold Segal space $X$.
  \item\ilb{item:cells-theta-grid-completeness-products}
    If $F\to G$ is a complete Segal equivalence, then so is $F\times H\to G\times H$ for every $H\in\PSh(\Theta_n)$.
\end{enumerate}
\end{lemma}
\begin{proof}[prf:cells-theta-grid-completeness]
\emph{Assertion~\lk{section*.3069}{\textup{{\textup  {(i)}}\null }}.}
The row $W$ is Segal by the partitions of $\Sigma^s[m]$.
The presheaf $\mathrm NJ$ is the colimit of the representables $\Delta^m$ over its category of simplices $\Delta_{/\mathrm NJ}$ (\lk{proposition.A.1.4}{Proposition\nobreakspace A.1.4\null }), and $\pi^*\Delta^m\cong\yo([m])$.
The category $\Delta_{/\mathrm NJ}$ is weakly contractible.
Indeed, a simplex of $\mathrm NJ$ is a nonempty list of objects of $J$, and prepending a fixed object $j$ defines an endofunctor of $\Delta_{/\mathrm NJ}$ that receives natural transformations from the identity and from the constant functor at the vertex $j$.
Suspension preserves colimits indexed by weakly contractible categories, because its summand $\{0,1\}$ is constant, and $\tilde\Sigma\yo(u)\cong\yo(\Sigma u)$ by \lk{section*.3067}{Lemma\nobreakspace A.3.2\null \nobreakspace\textup{{\textup  {(iv)}}\null }}.
Hence
\[
  \Map\bigl(\tilde\Sigma^s\pi^*\mathrm NJ,Z\bigr)
  \simeq\lim_{([m],x)\in(\Delta_{/\mathrm NJ})^{\op}}Z(\Sigma^s[m])
  \simeq\Map(\mathrm NJ,W),
\]
and $\Map(\tilde\Sigma^s\pi^*\Delta^0,Z)\simeq W_0$.
Thus $Z$ is local for the $s$th completeness map if and only if $W$ is complete (\lk{proposition.A.3.12}{Proposition\nobreakspace A.3.12\null }).
The criterion~\lk{equation.A.3}{Equation\nobreakspace A.3\null } is \cite[{Proposition~10.1}]{Rez10}.

\emph{Assertion~\lk{section*.3070}{\textup{{\textup  {(ii)}}\null }}.}
Both categories consist of the local objects for a small set of maps.
Hence both are accessible localizations by \cite[{Theorem~9.5.7.1, \href{https://kerodon.net/tag/06VH}{Tag\nobreakspace 06VH}}]{Lur18}.
By \lk{proposition.A.3.19}{Proposition\nobreakspace A.3.19\null } with $(k,m)=(n,0)$ and \lk{section*.480}{Lemma\nobreakspace 5.3.4\null \nobreakspace\textup{{\textup  {(ii)}}\null }}, $\delta_n^*$ is an equivalence from $\Seg(\Theta_n)$ to the category of reduced Segal $n$-fold simplicial spaces.
Let $Z\in\Seg(\Theta_n)$ and $X=\delta_n^*Z$.
Since $\delta_n(1^s,m,0^{n-s-1})=\Sigma^s[m]$, the row of~\lk{section*.3069}{\textup{{\textup  {(i)}}\null }} is $W_m=X_{1^s,m,0^{n-s-1}}$.
If $X$ is complete, then $Z\in\Seg^{\mathrm{cpl}}(\Theta_n)$.

Conversely, let $Z\in\Seg^{\mathrm{cpl}}(\Theta_n)$.
We show by induction on $a_1+\cdots+a_s$ that the row $m\mapsto X_{a_1,\ldots,a_s,m,0^{n-s-1}}$ is complete.
\begin{enumerate}[label=\textup{(\alph*)}]
  \item If $a_i=0$ for some $i$, the row is constant because $X$ is reduced, and hence it is complete.
  \item If $a_1=\cdots=a_s=1$, the row is $W$.
  \item Otherwise, $a_i\geq2$ for some $i$.
    The Segal condition in coordinate $i$ exhibits the row as the pullback of the rows in which $a_i$ is replaced by $1$ and by $a_i-1$ over the row in which $a_i$ is replaced by $0$.
    These three rows are complete by induction, and complete Segal spaces are closed under pullbacks.
\end{enumerate}

\emph{Assertion~\lk{section*.3071}{\textup{{\textup  {(iii)}}\null }}.}
For all $F\in\PSh(\Theta_n)$ and $Z\in\Seg^{\mathrm{cpl}}(\Theta_n)$, the map $\Map(F,Z)\to\Map(\delta_n^*F,\delta_n^*Z)$ is an equivalence.
Indeed, both sides carry colimits in $F$ to limits, and for $F=\yo(u)=\widehat u$, which is Segal by \lk{section*.3065}{Lemma\nobreakspace A.3.2\null \nobreakspace\textup{{\textup  {(ii)}}\null }}, the claim holds because $\delta_n^*$ is fully faithful on $\Seg(\Theta_n)$.
The assertion now follows from~\lk{section*.3070}{\textup{{\textup  {(ii)}}\null }}.

\emph{Assertion~\lk{section*.3072}{\textup{{\textup  {(iv)}}\null }}.}
Let $Z\in\Seg^{\mathrm{cpl}}(\Theta_n)$, and let $Z^H$ be the internal mapping presheaf.
It suffices to show that $Z^H\in\Seg^{\mathrm{cpl}}(\Theta_n)$, because $\Map(F\times H,Z)\simeq\Map(F,Z^H)$.
If $H$ is representable, this holds because Rezk's presentation is cartesian (\lk{section*.3064}{Lemma\nobreakspace A.3.2\null \nobreakspace\textup{{\textup  {(i)}}\null }}, \cite[{Proposition~11.5}]{Rez10}, \cite[{Proposition~2.11}]{Rez10}).
In general, $Z^H$ is a limit of presheaves $Z^{\yo(u)}$.
\end{proof}

\begin{lemma}[Base change over a globe]
\label{lem:cells-theta-globe-pullback}
Let $0\leq i\leq n$, and let $H\to\widehat{c_i}$ be a map in $\PSh(\Theta_n)$ (\lk{notation.A.3.1}{Notation\nobreakspace A.3.1\null }).
For every complete Segal equivalence $U\to V$ over $\widehat{c_i}$, the map
\[
  U\mathop{\times}_{\widehat{c_i}}H\longrightarrow V\mathop{\times}_{\widehat{c_i}}H
\]
is a complete Segal equivalence.
\end{lemma}
\begin{proof}[prf:cells-theta-globe-pullback]
Write $E=\widehat{c_i}$.

\emph{Step~1: it suffices to treat the binary-partition maps and the completeness maps $U\to V$, for all maps $V\to E$.}
Let $Z\in\Seg^{\mathrm{cpl}}(\Theta_n)$.
Colimits in $\PSh(\Theta_n)$ are universal (\cite[{Corollary~7.7.3.23, \href{https://kerodon.net/tag/05V5}{Tag\nobreakspace 05V5}}]{Lur18}, \cite[{Proposition~7.1.8.2 and its dual, \href{https://kerodon.net/tag/05QG}{Tag\nobreakspace 05QG}}]{Lur18}).
Hence the functor $K\mapsto\Map(K\times_EH,Z)$ on $\PSh(\Theta_n)_{/E}$ carries colimits to limits, and it is represented by a map $P\to E$ \cite[{Theorem~9.5.1.8, \href{https://kerodon.net/tag/06PY}{Tag\nobreakspace 06PY}}]{Lur18}.
Let $U\to V$ be a complete Segal equivalence.
The presheaf $E$ lies in $\Seg^{\mathrm{cpl}}(\Theta_n)$ by \lk{section*.3065}{Lemma\nobreakspace A.3.2\null \nobreakspace\textup{{\textup  {(ii)}}\null }}, so $\Map(V,E)\simeq\Map(U,E)$.
Hence the map $\Map(V,P)\to\Map(U,P)$ is an equivalence if and only if for every map $V\to E$, its fibre
\[
  \Map(V\mathop{\times}_EH,Z)\longrightarrow\Map(U\mathop{\times}_EH,Z)
\]
is an equivalence.
If the lemma holds for the generating maps, then $P$ is local for them, so $P\in\Seg^{\mathrm{cpl}}(\Theta_n)$.
Then the displayed map is an equivalence for every complete Segal equivalence $U\to V$ over $E$.

We prove the lemma for the generating maps by induction on $n$.
If $V\to E$ factors through a map $\yo(c_0)\to E$, the assertion is \lk{section*.3072}{Lemma\nobreakspace A.3.3\null \nobreakspace\textup{{\textup  {(iv)}}\null }} for the fibre of $H$ over this vertex.
This covers the case $i=0$ and the completeness map with $s=0$.
Let $i\geq1$.

\emph{Step~2: the binary-partition maps with $s=0$.}
Let $V=\widehat T$ with $T=([m];u_1,\ldots,u_m)$, let $U\to V$ be the partition at $0<k<m$, and let $q\colon T\to c_i$ be the strict functor that gives $V\to E$.
We restrict along $\delta_n$, fix $\mathbf b\in\Delta^{\times(n-1)}$, and show that the resulting map of simplicial spaces is inverted by Segalification.
The row of $\delta_n^*V$ at $\mathbf b$ is the nerve of the category $\mathcal A$ freely generated by the sets $\nu(u_j)_{\mathbf b}$ of arrows $j-1\to j$, and the row of $\delta_n^*E$ is the nerve of the category $\mathcal B$ with objects $0,1$ and nonidentity arrows $\nu(c_{i-1})_{\mathbf b}$ from $0$ to $1$ (\lk{section*.3066}{Lemma\nobreakspace A.3.2\null \nobreakspace\textup{{\textup  {(iii)}}\null }}).
The row of $\delta_n^*H$ is a colimit of simplices over $\mathrm N\mathcal B$.
Since base change and Segalification preserve colimits, we may replace it by one simplex $\Delta^\ell\to\mathrm N\mathcal B$.
The map in question becomes the inclusion
\begin{equation}\label{eq:cells-theta-globe-pullback-cut}
  \mathrm N(\mathcal C_{\leq k})\cup\mathrm N(\mathcal C_{\geq k})\longrightarrow\mathrm N(\mathcal C),
  \qquad
  \mathcal C=\mathcal A\mathop{\times}_{\mathcal B}[\ell],
\end{equation}
where $\mathcal C_{\leq k}$ and $\mathcal C_{\geq k}$ are the full subcategories on the objects $(a,b)$ with $a\leq k$ and with $a\geq k$ (\lk{lemma.1.1.6}{Lemma\nobreakspace 1.1.6\null }).

We show that~\lk{equation.A.4}{Equation\nobreakspace A.4\null } is a transfinite composite of pushouts of inner horn inclusions.
Passing to opposite categories exchanges the two values of $q$, so we may assume that $q(k)=0$.
Every nonidentity arrow of $\mathcal C$ increases at least one coordinate.
A nondegenerate simplex of $\mathrm N(\mathcal C)$ outside the union is therefore a chain of distinct objects, some with $a<k$ and some with $a>k$.
Let $x=(a,b)$ be its last vertex with $a<k$, and put $z=(k,b)$.
Since $q$ is constant on $\{0,\ldots,k\}$, the arrow of the chain that leaves $x$ factors uniquely as $x\to z$ with second coordinate $\id_b$, followed by an arrow out of $z$.
Hence inserting $z$ after $x$ is a bijection from the chains outside the union in which $z$ does not follow $x$ to the chains $\tau$ in which it does.
Its inverse deletes $z$.

Attach the simplices $\tau$ in the order of increasing dimension and, in each dimension, in an order of their vertices $x$ that extends the product order.
The face of $\tau$ that deletes $z$ is inner and is attached together with $\tau$.
Every other face of $\tau$ is already present:
\begin{enumerate}[label=\textup{(\alph*)}]
  \item a face that contains $x$ lies in the union, or it contains $z$ after $x$ and has smaller dimension than $\tau$;
  \item the face that deletes $x$ lies in the union, or its last vertex with $a<k$ is smaller than $x$, and it belongs to a pair whose larger simplex has at most the dimension of $\tau$.
\end{enumerate}
This proves the claim.
Segalification inverts inner horn inclusions \cite[{Lemma~3.5}]{JT07} and their pushouts and transfinite composites.
Since Segalification in the first coordinate is computed separately for each $\mathbf b$, the map $\delta_n^*(U\times_EH)\to\delta_n^*(V\times_EH)$ is inverted by mapping into every $n$-fold simplicial space whose rows in the first coordinate are Segal.
The assertion follows by \lk{section*.3071}{Lemma\nobreakspace A.3.3\null \nobreakspace\textup{{\textup  {(iii)}}\null }}.

\emph{Step~3: the suspended generators.}
The remaining generators are the maps $\tilde\Sigma U'\to\tilde\Sigma V'$ for the generators $U'\to V'$ of $\Theta_{n-1}$ (\lk{section*.3067}{Lemma\nobreakspace A.3.2\null \nobreakspace\textup{{\textup  {(iv)}}\null }}).
A map $\tilde\Sigma V'\to E=\tilde\Sigma\widehat{c_{i-1}}$ that does not factor through a vertex is the suspension of a map $V'\to\widehat{c_{i-1}}$, because $\tilde\Sigma V'$ is the discrete nerve of a suspension.
For $p\geq0$, restrict along the functor $\Theta_{n-1}\to\Theta_n$, $u\mapsto([p];u,\ldots,u)$.
The map $\tilde\Sigma U'\to\tilde\Sigma V'$ restricts to the coproduct of the identity of $\{0,1\}$ and $p$ copies of $U'\to V'$, and $E$ restricts to $\{0,1\}\amalg\coprod_{r=1}^p\widehat{c_{i-1}}$.
Let $H_{p,r}$ be the part of the restriction of $H$ over the $r$th summand.
After base change along $H\to E$, the map is the coproduct of an identity and the maps
\[
  U'\mathop{\times}_{\widehat{c_{i-1}}}H_{p,r}
  \longrightarrow
  V'\mathop{\times}_{\widehat{c_{i-1}}}H_{p,r}
  \qquad(1\leq r\leq p),
\]
which are complete Segal equivalences by induction.
For every reduced complete $n$-fold Segal space $X$ and every $p\geq0$, the $(n-1)$-fold simplicial space $X_{p,\bullet}$ is reduced, Segal, and complete.
Localization onto the $n$-fold simplicial spaces with this property is computed in each outer degree $p$.
By \lk{section*.3071}{Lemma\nobreakspace A.3.3\null \nobreakspace\textup{{\textup  {(iii)}}\null }} for $n-1$, it inverts $\delta_n^*(\tilde\Sigma U'\times_EH)\to\delta_n^*(\tilde\Sigma V'\times_EH)$, and hence so does mapping into $X$.
The assertion follows by \lk{section*.3071}{Lemma\nobreakspace A.3.3\null \nobreakspace\textup{{\textup  {(iii)}}\null }} for $n$.
\end{proof}

\begin{lemma}[The restricted nerve of a theory]
\label{lem:cells-theta-axiom-tests}
Let $f\colon\Gaunt_n^\omega\hookrightarrow\Catn{n}$ be the embedding of the category of compact gaunt strict $n$-categories (\lk{convention.1.1.7}{Convention\nobreakspace 1.1.7\null }).
For every $C\in\Catn{n}$, the presheaf $T\mapsto\Map(fT,C)$ on $\Theta_n$ lies in $\Seg^{\mathrm{cpl}}(\Theta_n)$ (\lk{notation.A.3.1}{Notation\nobreakspace A.3.1\null }).
\end{lemma}
\begin{proof}[prf:cells-theta-axiom-tests]
For $n=0$ there is no condition.
Let $n\geq1$ and $0\leq s<n$.
We use Axioms~C.3 and~C.4 of \cite[{\S7}]{BSP21}.

\emph{Step~1: base change.}
All strict $n$-categories in this proof are gaunt with finitely many cells.
They are compact, because filtered colimits of gaunt strict $n$-categories are computed on sets of cells.
The functor $f$ preserves their fibre products over globes, because it is fully faithful and globes detect equivalences (\lk{section*.3079}{Theorem\nobreakspace A.3.8\null \nobreakspace\textup{{\textup  {(iii)}}\null }}).
By Axiom~C.3, base change along a functor $fA'\to fc_j$ preserves colimits.
Thus every decomposition $fA_1\amalg_{fA_0}fA_2\simeq fA$ over $fc_j$ and every strict functor $A'\to c_j$ give
\begin{equation}\label{eq:cells-theta-axiom-base-change}
  f(A_1\times_{c_j}A')\mathop{\amalg}_{f(A_0\times_{c_j}A')}f(A_2\times_{c_j}A')\simeq f(A\times_{c_j}A').
\end{equation}
Moreover, $\Sigma^sB\times_{\Sigma^sD}\Sigma^sB'=\Sigma^s(B\times_DB')$ for strict functors $B\to D\leftarrow B'$.

\emph{Step~2: the Segal condition.}
Let $T=([m];u_1,\ldots,u_m)$ and $0<k<m$, and let $T_{\leq k}$ and $T_{\geq k}$ be its full subcategories on $\{0,\ldots,k\}$ and $\{k,\ldots,m\}$.
Let $T_{\leq k}\to[1]$ send only $k$ to $1$, and let $T_{\geq k}\to[1]$ send only $k$ to $0$.
Then
\[
  T\cong T_{\leq k}\mathop{\times}_{[1]}[2]\mathop{\times}_{[1]}T_{\geq k},
\]
where the two maps $[2]\to[1]$ have values $(0,1,1)$ and $(0,0,1)$.
Indeed, the fibres over $0,1,2\in[2]$ are the part of $T$ before $k$, the vertex $k$, and the part after $k$, and for $a<k<b$ the hom-category from $a$ to $b$ is $\Hom_T(a,k)\times\Hom_T(k,b)$.
The same fibre products for the subcategories $\{0,1\}$, $\{1\}$, $\{1,2\}$ of $[2]$ are $T_{\leq k}$, $\{k\}$, $T_{\geq k}$.
By Axiom~C.4, $f$ preserves the pushout $\Sigma^s[2]=c_{s+1}\amalg_{c_s}c_{s+1}$.
Applying~\lk{equation.A.5}{Equation\nobreakspace A.5\null } over $c_{s+1}=\Sigma^s[1]$ twice gives
\[
  f\Sigma^sT_{\leq k}\mathop{\amalg}_{fc_s}f\Sigma^sT_{\geq k}\simeq f\Sigma^sT.
\]

\emph{Step~3: completeness.}
The square $[1]\times[1]$ is the union of its two maximal chains, which meet in the diagonal.
By Axiom~C.4, $f$ preserves the $s$-fold suspension of this pushout.
The points of the square with minimum $0$ and maximum $1$ are $(0,1)$ and $(1,0)$.
Each chain contains one of them, and the diagonal contains neither.
Hence~\lk{equation.A.5}{Equation\nobreakspace A.5\null }, applied along $\Sigma^s\{0\}\to\Sigma^s[1]$ for the minimum $[1]\times[1]\to[1]$ and along $\Sigma^s\{1\}\to\Sigma^s[1]$ for the maximum, gives
\[
  fc_s\mathop{\amalg}_{f\Sigma^s\varnothing}fc_s\simeq f\Sigma^s([0]\amalg[0]).
\]
Base change of this decomposition along $c_{s+1}=\Sigma^s[1]\to\Sigma^s[0]=c_s$ gives
\[
  fc_{s+1}\mathop{\amalg}_{f\Sigma^s\varnothing}fc_{s+1}\simeq f\Sigma^s([1]\amalg[1]).
\]
Finally, Axiom~C.4 contains the equivalence
\[
  f\Sigma^s[3]\mathop{\amalg}_{f\Sigma^s(\{0,2\}\amalg\{1,3\})}f\Sigma^s([0]\amalg[0])\xrightarrow{\ \simeq\ }fc_s.
\]
Put $W_m=\Map(f\Sigma^s[m],C)$ and $Q=\Map(f\Sigma^s\varnothing,C)$.
Mapping the last equivalence into $C$ gives
\[
  W_0\simeq W_3\mathop{\times}_{W_1\times_QW_1}(W_0\times_QW_0)\simeq W_3\mathop{\times}_{W_1\times W_1}(W_0\times W_0).
\]
This is~\lk{equation.A.3}{Equation\nobreakspace A.3\null }, so the assertion follows from \lk{section*.3069}{Lemma\nobreakspace A.3.3\null \nobreakspace\textup{{\textup  {(i)}}\null }}.
\end{proof}

\begin{theorem}[{Reduced complete Segal model, \cite[{Theorem~14.6}]{BSP21}}]
\label{src:cells-segal-model}
Let $n\geq0$.
Reduced complete $n$-fold Segal spaces (\lk{definition.1.1.13}{Definition\nobreakspace 1.1.13\null }) form an accessible localization of $\Fun((\Delta^{\op})^n,\Spa)$ and a theory of $(\infty,n)$-categories in the sense of \lk{convention.1.1.7}{Convention\nobreakspace 1.1.7\null }.
There is a fully faithful nerve functor
\[
  N_n\colon\Catn{n}\hookrightarrow\Fun\bigl((\Delta^{\op})^n,\Spa\bigr)
\]
whose essential image consists of the reduced complete $n$-fold Segal spaces, with $N_0=\id_{\Spa}$.
There are natural equivalences $N_nA\simeq\nu(A)$ for compact gaunt strict $n$-categories $A$ (\lk{definition.1.1.15}{Definition\nobreakspace 1.1.15\null }), $(N_nC)_{1^k0^{n-k}}\simeq\Map(c_k,C)$ for $0\leq k\leq n$, and $(N_1C)_m\simeq\Map([m],C)$ for $m\geq0$.
Under $(N_nC)_{1^k0^{n-k}}\simeq\Map(c_k,C)$, for every $0\leq i<k\leq n$ and every $C\in\Catn{n}$, the face maps $(\sigma_i^-)^*$ and $(\sigma_i^+)^*$ identify with the simplicial face maps in coordinate $i+1$:
\[
  (\sigma_i^-)^*\simeq d_1,\qquad
  (\sigma_i^+)^*\simeq d_0\colon
  (N_nC)_{1^k0^{n-k}}\longrightarrow(N_nC)_{1^i,0,1^{k-i-1},0^{n-k}}\simeq(N_nC)_{1^i0^{n-i}}.
\]
For $n=1$, the complete Segal model is also given by Joyal--Tierney \cite[{Theorem~4.12}]{JT07}.
\end{theorem}
\begin{proof}[prf:cells-segal-model]
Let $f\colon\Gaunt_n^\omega\hookrightarrow\Catn{n}$ be as in \lk{lemma.A.3.5}{Lemma\nobreakspace A.3.5\null }.
For $n=0$, the globe $fc_0$ is terminal (\lk{section*.3079}{Theorem\nobreakspace A.3.8\null \nobreakspace\textup{{\textup  {(iii)}}\null }}), so $fA\simeq\Map(fc_0,fA)\simeq A$ for every finite set $A$, and $N_0=\id_{\Spa}$ has the stated properties.
Let $n\geq1$.
Write $\mathcal D=\Seg^{\mathrm{cpl}}(\Theta_n)$ and $g\colon\Gaunt_n^\omega\hookrightarrow\mathcal D$, $A\mapsto\widehat A$, which is fully faithful by \lk{section*.3065}{Lemma\nobreakspace A.3.2\null \nobreakspace\textup{{\textup  {(ii)}}\null }}.
The category $\mathcal D$ is presentable by \lk{section*.3070}{Lemma\nobreakspace A.3.3\null \nobreakspace\textup{{\textup  {(ii)}}\null }}.

\emph{Step~1: $(\mathcal D,g)$ satisfies Axioms~C.1--C.4 of \cite[{\S7}]{BSP21}.}

\emph{Axiom~C.1.}
We show that $g$ is dense.
For $T\in\Theta_n$, $gT=\yo(T)$ is representable (\lk{lemma.1.1.20}{Lemma\nobreakspace 1.1.20\null }).
For all $Y\in\mathcal D$ and $A\in\Gaunt_n^\omega$,
\[
  \Map_{\mathcal D}(gA,Y)\simeq\lim_{(T\to A)\in((\Theta_n)_{/A})^{\op}}Y(T)
\]
by \lk{proposition.A.1.4}{Proposition\nobreakspace A.1.4\null }.
Hence the presheaf $\Map_{\mathcal D}(g-,Y)$ on $\Gaunt_n^\omega$ is the right Kan extension of $Y$ from $\Theta_n$, and
\[
  \Map\bigl(\Map_{\mathcal D}(g-,X),\Map_{\mathcal D}(g-,Y)\bigr)\simeq\Map_{\PSh(\Theta_n)}(X,Y)=\Map_{\mathcal D}(X,Y)
\]
for all $X,Y\in\mathcal D$.

\emph{Axiom~C.2.}
In $\mathcal D$, the binary partitions present $\yo(\Sigma^s([m];u_1,\ldots,u_m))$ as an iterated pushout of the objects $\yo(\Sigma^{s+1}u_j)$ over $\yo(c_s)$.
Repeating this for each $u_j$ presents every representable by globes.
Hence the globes generate $\mathcal D$ under colimits.

\emph{Axiom~C.3.}
Let $H\to gc_i$ be a map in $\mathcal D$.
A colimit in $\mathcal D$ is the localization $K\to K'$ of the colimit $K$ in $\PSh(\Theta_n)$.
If the diagram lies over $gc_i\in\mathcal D$, then so does $K\to K'$.
Base change along $H\to gc_i$ preserves the colimit $K$, and by \lk{lemma.A.3.4}{Lemma\nobreakspace A.3.4\null } it carries $K\to K'$ to a complete Segal equivalence, whose target lies in $\mathcal D$.
Hence base change along $H\to gc_i$ preserves colimits in $\mathcal D$.

\emph{Axiom~C.4.}
We show that $g$ preserves the four families of fundamental pushouts \cite[{Notation~6.5}]{BSP21}.
Pushouts of sets along injections are pushouts of spaces (\lk{lemma.1.1.6}{Lemma\nobreakspace 1.1.6\null }), and $\tilde\Sigma$ preserves pushouts (\lk{section*.3061}{Notation\nobreakspace A.3.1\null \nobreakspace\textup{{\textup  {(2)}}\null }}).
Every globular sum is connected.
Hence for all $0\leq s<n$ and all strict $(n-s)$-categories $B_1,B_2$,
\begin{equation}\label{eq:cells-theta-suspended-union}
  \widehat{\Sigma^sB_1}\mathop{\amalg}_{\widehat{\Sigma^s\varnothing}}\widehat{\Sigma^sB_2}\cong\widehat{\Sigma^s(B_1\amalg B_2)}.
\end{equation}
\begin{enumerate}[label=\textup{(\Alph*)}]
  \item For $B_1=B_2=[0]$, \lk{equation.A.6}{Equation\nobreakspace A.6\null } decomposes the boundary $\Sigma^s([0]\amalg[0])$ of $c_{s+1}$ into two copies of $c_s$ along $\Sigma^s\varnothing$.
    In the remaining case, both sides are empty.
  \item The decompositions $c_k\amalg_{c_i}c_k$ are suspended binary partitions.
  \item Let $j,k\geq1$.
    The hom-category of $c_j\times c_k$ between two objects of $\{0,1\}^2$ is nonempty only if they are in increasing order.
    Hence every functor $T\to c_j\times c_k$ factors through the full subcategory on one of the two maximal chains of $\{0,1\}^2$.
    These subcategories are $([2];c_{j-1},c_{k-1})$ and $([2];c_{k-1},c_{j-1})$, and they meet in $\Sigma(c_{j-1}\times c_{k-1})$.
    Thus $\widehat{c_j\times c_k}$ is the required pushout, and $\tilde\Sigma^i$ gives the general case.
  \item Let $0\leq s<n$, let $Z\in\mathcal D$, and put $W_m=Z(\Sigma^s[m])$.
    By~\lk{equation.A.6}{Equation\nobreakspace A.6\null }, mapping
    \[
      \widehat{\Sigma^s[3]}\mathop{\amalg}_{\widehat{\Sigma^s(\{0,2\}\amalg\{1,3\})}}\widehat{\Sigma^s([0]\amalg[0])}\longrightarrow\widehat{c_s}
    \]
    into $Z$ gives the map~\lk{equation.A.3}{Equation\nobreakspace A.3\null }, which is an equivalence by \lk{section*.3069}{Lemma\nobreakspace A.3.3\null \nobreakspace\textup{{\textup  {(i)}}\null }}.
\end{enumerate}

\emph{Step~2: the functor $R\colon\Catn{n}\to\mathcal D$, $R(C)(T)=\Map(fT,C)$, is an equivalence, and $Rf\simeq g$.}
The functor $R$ takes values in $\mathcal D$ by \lk{lemma.A.3.5}{Lemma\nobreakspace A.3.5\null }, and $Rf\simeq g$ because $f$ is fully faithful.
The colimit-preserving extension $\PSh(\Theta_n)\to\Catn{n}$ of $f|_{\Theta_n}$ \cite[{Theorem~8.4.0.3, \href{https://kerodon.net/tag/03W9}{Tag\nobreakspace 03W9}}]{Lur18} restricts to a left adjoint $M\colon\mathcal D\to\Catn{n}$ of $R$.
The counit of $M\dashv R$ gives a transformation $\varepsilon\colon Mg\simeq MRf\to f$, which is invertible on $\Theta_n$.
By Axiom~C.5 for $\Catn{n}$ and Step~1, there are a left adjoint $L\colon\Catn{n}\to\mathcal D$ and a transformation $\eta\colon Lf\to g$ that is invertible on globes.
Consider
\[
  MLf\xrightarrow{\ M\eta\ }Mg\xrightarrow{\ \varepsilon\ }f,
  \qquad
  LMg\xrightarrow{\ L\varepsilon\ }Lf\xrightarrow{\ \eta\ }g.
\]
Since $f$ and $g$ are dense and $ML$ and $LM$ preserve colimits, these composites extend to transformations $ML\to\id_{\Catn{n}}$ and $LM\to\id_{\mathcal D}$ \cite[{Lemma~9.2}]{BSP21}.
Both are invertible on globes, and the objects on which they are invertible are closed under colimits.
By Axiom~C.2 for both categories, they are equivalences.
Hence $M$ is an equivalence, and so is its right adjoint $R$.

\emph{Step~3: the nerve.}
Put $N_n=\delta_n^*R$.
By Step~2 and \lk{section*.3070}{Lemma\nobreakspace A.3.3\null \nobreakspace\textup{{\textup  {(ii)}}\null }}, $N_n$ is fully faithful, and its essential image is the accessible localization of reduced complete $n$-fold Segal spaces.
This category is a theory of $(\infty,n)$-categories, because $\Catn{n}$ is one.
For $A\in\Gaunt_n^\omega$, $N_nA\simeq\delta_n^*\widehat A\cong\nu(A)$ by \lk{section*.3066}{Lemma\nobreakspace A.3.2\null \nobreakspace\textup{{\textup  {(iii)}}\null }}.
Since $\delta_n(1^k,0^{n-k})=\Sigma^k[0]=c_k$ and $\delta_1=\id_\Delta$, the formulas for $(N_nC)_{1^k0^{n-k}}$ and $(N_1C)_m$ follow from $N_n(C)_{\mathbf m}=\Map(f\delta_n(\mathbf m),C)$.
In coordinate $i+1$, $\delta_n$ carries the face $[0]\to[1]$ that omits $1$ to the $i$-fold suspension of the inclusion of the initial object into $\Sigma^{k-i}[0]$, which is $\sigma_i^-$.
It carries the face that omits $0$ to $\sigma_i^+$.
This proves the face formulas.
\end{proof}

\begin{theorem}[{Complete Segal spaces model $\infty$-categories \cite[{Theorem~4.12}]{JT07}}]
\label{src:emod-jt07-complete-segal}
By Joyal--Tierney \cite[{Theorem~4.12}]{JT07}, the Segal nerve functor $G_\infty\colon\CatInf\hookrightarrow\Fun(\Delta^{\op},\Spa)$, $G_\infty(\cC)_m=\Fun(\Delta^m,\cC)^{\simeq}$, is a fully faithful right adjoint whose left adjoint $G_\infty^{\mathrm L}\colon\Fun(\Delta^{\op},\Spa)\to\CatInf$ exhibits the essential image of $G_\infty$ as the reflective full subcategory of complete Segal spaces.
\end{theorem}

\begin{theorem}[{Compact gaunt categories and globe detection, \cite[{Corollary~12.3, Notation~6.5, Axiom~C.4, and Remark~7.1}]{BSP21}}]
\label{src:cells-gaunt-nerves}
Let $n\geq0$.
\begin{enumerate}[label=\textup{(\roman*)}]
  \item\ilb{item:cells-gaunt-nerves-local}
    For every compact gaunt strict $n$-category $A$, the strict $n$-fold nerve $\nu(A)$ (\lk{definition.1.1.15}{Definition\nobreakspace 1.1.15\null }) is a reduced complete $n$-fold Segal space (\cite[{Corollary~12.3}]{BSP21}, \cite[{Corollary~7.3.8.7, \href{https://kerodon.net/tag/06TJ}{Tag\nobreakspace 06TJ}}]{Lur18}).
  \item\ilb{item:cells-gaunt-nerves-pushouts}
    The functor from compact gaunt strict $n$-categories into $\Catn{n}$ is fully faithful and preserves the pushouts $c_k\amalg_{c_i}c_k$ for all $0\leq i<k\leq n$ \cite[{Notation~6.5 and \S7, Axiom~C.4}]{BSP21}.
  \item\ilb{item:cells-gaunt-nerves-detect}
    A functor $f\colon C\to D$ in $\Catn{n}$ is an equivalence if and only if $\Map(c_k,f)$ is an equivalence for every $0\leq k\leq n$ \cite[{Remark~7.1}]{BSP21}.
\end{enumerate}
\end{theorem}

\begin{proposition}[{Degeneracies in complete Segal spaces, \cite[{\S5.7, Lemma~5.8, and \S6}]{Rez00}}]
\label{src:cells-complete-segal-degeneracy}
In every complete Segal space $W$, the degeneracy map $s_0\colon W_0\to W_1$ is an equivalence onto the union of components $W_{\mathrm{eq}}\subseteq W_1$ of equivalences \cite[{\S5.7, Lemma~5.8, and \S6}]{Rez00}.
\end{proposition}

\begin{theorem}[{Gaunt strict categories, \cite[{Lemma~10.2}]{BSP21}}]
\label{src:pcpd-bsp21-gaunt}
Let $n\geq0$.
Under the reduced complete Segal nerve $N_n$ (\lk{convention.1.1.16}{Convention\nobreakspace 1.1.16\null }), the full subcategory of $0$-truncated objects of $\Catn{n}$ is equivalent to $\Gaunt_n$ (\lk{definition.1.1.11}{Definition\nobreakspace 1.1.11\null }) \cite[{Lemma~10.2}]{BSP21}.
This equivalence restricts to the identity on compact gaunt strict $n$-categories (\lk{theorem.A.3.8}{Theorem\nobreakspace A.3.8\null }), and for every $0\leq k\leq n$, it identifies $(-)_{\leq k}\colon\Catn{n}\to\Catn{k}$ (\lk{notation.1.1.25}{Notation\nobreakspace 1.1.25\null }) with the functor $\Gaunt_n\to\Gaunt_k$ that discards all cells of dimension greater than $k$.
\end{theorem}

\begin{proposition}[Equivalences in a Segal space {\cite[{Theorem~6.2}]{Rez00}}]
\label{src:unival-rezk-hoequiv}
Let $\mathrm NJ$ be the discrete nerve of the walking isomorphism (\lk{notation.2.2.1}{Notation\nobreakspace 2.2.1\null }), and let $\iota\colon\Delta^1\to\mathrm NJ$ be an edge between the two objects of $J$.
For every Segal space $W$, which need not be complete, restriction along $\iota$ is an equivalence
\[
  \Map_{\PSh(\Delta)}(\mathrm NJ,W)\xrightarrow{\ \simeq\ }W_1^{\mathrm{eq}}\subseteq W_1
\]
onto the union of the path components of homotopy equivalences in~$W$.
\end{proposition}

\begin{proposition}[{Completeness criterion, \cite[{Definition~14.1}]{BSP21}}]
\label{src:cpd-completeness-criterion}
A Segal space $W\in\Fun(\Delta^{\op},\Spa)$ is complete (\lk{definition.1.1.13}{Definition\nobreakspace 1.1.13\null }) if and only if the map $W_0\to\Map(\mathrm{N}J,W)$ induced by $\mathrm{N}J\to\Delta^0$ (\lk{notation.2.2.1}{Notation\nobreakspace 2.2.1\null }) is an equivalence \cite[{Definition~14.1}]{BSP21}.
\end{proposition}

\begin{proposition}[Complete Segal equivalences between Segal spaces are Dwyer--Kan {\cite[{Theorem~7.7}]{Rez00}}]
\label{src:cpd-rezk-dk-css}
Let $f\colon U\to V$ be a morphism in $\Seg(\Delta)\subseteq\Fun(\Delta^{\op},\Spa)$.
Then $f$ becomes an equivalence after localization into complete Segal spaces (\cite[{Theorem~7.2}]{Rez00}) if and only if $f$ is a Dwyer--Kan equivalence.
In that case, for every $x,y\in U_0$ the induced map on derived endpoint fibres
\[
  \fib_{(x,y)}\bigl((d_1,d_0)\colon U_1\longrightarrow U_0\times U_0\bigr)
  \xrightarrow{\ \simeq\ }
  \fib_{(f_0(x),f_0(y))}\bigl((d_1,d_0)\colon V_1\longrightarrow V_0\times V_0\bigr)
\]
is an equivalence of spaces.
\end{proposition}

\begin{proposition}[{Automorphisms of $\Theta_n$, \cite[{Theorem~4.5.5}]{AGG15}}]
\label{src:edict-agg15-theta-automorphisms}
For every $n\geq0$, the cell-reversal involutions $\opd{1},\ldots,\opd{n}$ induce an isomorphism of discrete monoidal groupoids
\[
  (\Z/2)^n\xrightarrow{\;\simeq\;}\Aut(\Theta_n).
\]
\end{proposition}

\begin{proposition}[{Berger's wreath recursion, \cite[{Definition~6.1}]{BSP21}}]
\label{src:edict-bsp21-wreath-recursion}
Joyal's category satisfies Berger's wreath recursion $\Theta_0=\{\bullet\}$ and $\Theta_n=\Delta\wr\Theta_{n-1}$ for every $n\geq1$, with $\Theta_1=\Delta$.
Under the strict embedding, $([m];a_1,\ldots,a_m)$ is the globular sum
\[
  \Sigma a_1\mathop{\amalg}_{c_0}\cdots\mathop{\amalg}_{c_0}\Sigma a_m,
\]
in which the target of each suspension is attached to the source of the next \cite[{\S6}]{BSP21}.
The empty list gives $c_0$.
\end{proposition}

\begin{proposition}[{Objects of $\Theta_k$ are rigid (\cite[{Paragraph~4.1.4}]{AGG15})}]
\label{src:exit-agg15-theta-rigidity}
For every $k\geq0$ and every object $T\in\Theta_k$, one has $\Aut_{\Theta_k}(T)=\{\id_T\}$ \cite[{Paragraph~4.1.4}]{AGG15}.
\end{proposition}

\begin{proposition}[{Complete Segal $\Theta_n$-spaces model $\Catn{n}$ (\cite{Rez10}, \cite{BSP21})}]
\label{src:nerve-theta-rigid-embedding}
Let $n\geq0$.
The restricted nerve $N_{\Theta_n}$ (\lk{notation.5.3.5}{Notation\nobreakspace 5.3.5\null }) is a fully faithful functor $\Catn{n}\to\Seg(\Theta_n)$ (\lk{definition.5.3.1}{Definition\nobreakspace 5.3.1\null }).
Its essential image is the category $\Seg^{\mathrm{cpl}}(\Theta_n)$ of complete Segal $\Theta_n$-spaces (\lk{notation.A.3.1}{Notation\nobreakspace A.3.1\null }), and it admits a left adjoint.
Restriction along $\delta_n$ (\lk{construction.5.3.2}{Construction\nobreakspace 5.3.2\null }) identifies $\Seg^{\mathrm{cpl}}(\Theta_n)$ with the category of reduced complete $n$-fold Segal spaces, and there is a natural equivalence $\delta_n^*N_{\Theta_n}\simeq N_n$ with the nerve of \lk{convention.1.1.16}{Convention\nobreakspace 1.1.16\null }.

Complete Segal $\Theta_n$-spaces are due to Rezk \cite[{\S11, especially \S\S11.4--11.6}]{Rez10}, and their comparison with $n$-fold complete Segal spaces is stated by Barwick and Schommer-Pries \cite[{Theorem~14.6 and Corollary~14.7}]{BSP21}.
\end{proposition}
\begin{proof}[prf:nerve-theta-rigid-embedding]
By \lk{section*.3070}{Lemma\nobreakspace A.3.3\null \nobreakspace\textup{{\textup  {(ii)}}\null }}, $\delta_n^*$ is an equivalence from $\Seg^{\mathrm{cpl}}(\Theta_n)$ to the category of reduced complete $n$-fold Segal spaces.
Let $H$ be an inverse.
For $u\in\Theta_n$, the representable $\yo(u)$ lies in $\Seg^{\mathrm{cpl}}(\Theta_n)$, and $\delta_n^*\yo(u)\cong\nu(u)\simeq N_nu$ (\lk{lemma.A.3.2}{Lemma\nobreakspace A.3.2\null }, \lk{theorem.A.3.6}{Theorem\nobreakspace A.3.6\null }).
Hence for every $D\in\Catn{n}$,
\[
  (HN_nD)(u)
  \simeq\Map\bigl(\delta_n^*\yo(u),N_nD\bigr)
  \simeq\Map(N_nu,N_nD)
  \simeq\Map(u,D)
  =N_{\Theta_n}(D)(u),
\]
naturally in $u$ and $D$.
Thus $N_{\Theta_n}\simeq HN_n$, and $N_n$ is an equivalence onto the category of reduced complete $n$-fold Segal spaces by \lk{theorem.A.3.6}{Theorem\nobreakspace A.3.6\null }.
The left adjoint is the restriction to $\Seg(\Theta_n)$ of the localization of $\PSh(\Theta_n)$ onto $\Seg^{\mathrm{cpl}}(\Theta_n)$ (\lk{section*.3070}{Lemma\nobreakspace A.3.3\null \nobreakspace\textup{{\textup  {(ii)}}\null }}).
\end{proof}

\begin{proposition}[{Gaunt categories are discrete complete Segal $\Theta_n$-spaces (\cite{Rez10})}]
\label{src:nerve-rez10-gaunt-theta}
Let $n\geq0$.
A strict $n$-category is gaunt (called \emph{rigid} in \cite{Rez10}) if and only if its discrete nerve on $\Theta_n$ is a complete Segal $\Theta_n$-space \cite[{Propositions~11.22--11.24}]{Rez10}.
Every $u\in\Theta_n$ is gaunt by \lk{notation.1.1.12}{Notation\nobreakspace 1.1.12\null }, and its representable $\yo(u)$ identifies with its discrete nerve \cite[{Corollary~3.10 and \S11.2}]{Rez10}, so the Yoneda embedding $\yo\colon\Theta_n\hookrightarrow\PSh(\Theta_n)$ factors through the essential image of $N_{\Theta_n}$ (\lk{proposition.A.3.17}{Proposition\nobreakspace A.3.17\null }).
\end{proposition}

\begin{proposition}[{Restriction to iterated simplicial objects, cf.\ \cite[{Theorem~4.1 and Corollary~4.2}]{Hau17}}]
\label{src:nerve-hau17-theta-iterated}
Let $k,m\geq0$, with $\Theta_j$ and $\Seg(\Theta_j)$ as in \lk{notation.1.1.12}{Notation\nobreakspace 1.1.12\null } and \lk{definition.5.3.1}{Definition\nobreakspace 5.3.1\null }.
Define $\tau_{k,m}\colon\Delta^{\times k}\times\Theta_m\to\Theta_{m+k}$ recursively by $\tau_{0,m}=\id_{\Theta_m}$ and $\tau_{k,m}=\tau_{1,m+k-1}\circ(\id_\Delta\times\tau_{k-1,m})$ for $k\geq1$, where
\[
  \tau_{1,j}\colon\Delta\times\Theta_j\longrightarrow\Theta_{j+1},
  \qquad ([r],u)\longmapsto([r];u,\ldots,u).
\]
Define full subcategories $\cR_{k,m}\hookrightarrow\Fun((\Delta^{\op})^{\times k},\Seg(\Theta_m))$ recursively by $\cR_{0,m}=\Seg(\Theta_m)$ and, for $k\geq1$, letting $\cR_{k,m}$ consist of those simplicial objects $Z\colon\Delta^{\op}\to\cR_{k-1,m}$ such that:
\begin{enumerate}[label=\textup{(\arabic*)}]
  \item for every $r\geq2$, the spine map $Z([r])\to Z([1])\times_{Z([0])}\cdots\times_{Z([0])}Z([1])$ is an equivalence;
  \item the degree-$0$ object $Z([0])$ is a constant presheaf on $\Delta^{\times(k-1)}\times\Theta_m$.
\end{enumerate}
Then precomposition with $\tau_{k,m}$ restricts to an equivalence of $\infty$-categories
\[
  \tau_{k,m}^*\colon\Seg(\Theta_{m+k})\xrightarrow{\ \simeq\ }\cR_{k,m}.
\]
\end{proposition}
\begin{proof}[prf:nerve-hau17-theta-iterated]
Write $\cC_j:=\Seg(\Theta_j)$ for $j\geq0$.
For each $j\geq0$, let $i_j\colon\Theta_{j,\mathrm{i}}\to\Theta_j$ be the inclusion of the wide subcategory of inert morphisms (\cite[{Definition~2.2}]{Hau17}), and let $\gamma_j\colon\mathbb{G}_j\hookrightarrow\Theta_{j,\mathrm{i}}$ be the inclusion of the full subcategory on the globes $c_0,\ldots,c_j$ (\lk{notation.1.1.10}{Notation\nobreakspace 1.1.10\null }, \cite[{Definition~2.3}]{Hau17}).
Put $\cD_j:=\PSh(\mathbb{G}_j)$, and write $\overline{Z}:=\gamma_{j,*}Z\in\PSh(\Theta_{j,\mathrm{i}})$ for the right Kan extension of $Z\in\cD_j$ along $\gamma_j^{\op}$.
Then $\gamma_j^*\dashv\gamma_{j,*}$ restricts to an adjoint equivalence between $\cD_j$ and the full subcategory $\cP_{\mathrm{Seg}}(\Theta_{j,\mathrm{i}})\hookrightarrow\PSh(\Theta_{j,\mathrm{i}})$ of presheaves right Kan extended from $\mathbb{G}_j^{\op}$ (\cite[{Definition~2.4}]{Hau17}, \cite[{dual of Corollary~7.3.6.15, \href{https://kerodon.net/tag/030S}{Tag\nobreakspace 030S}}]{Lur18}).
Write $R_j:=\gamma_j^*\circ i_j^*\colon\cC_j\to\cD_j$, and write $\const_j\colon\Spa\to\PSh(\Theta_j)$ and $\const_{\mathbb{G}_j}\colon\Spa\to\cD_j$ for the constant-presheaf functors.

We prove in Steps~1--6 that $\tau_{1,m}^*\colon\cC_{m+1}\to\cR_{1,m}$ is an equivalence for every $m\geq0$, and deduce the general case by induction on $k$ in Step~7.

\emph{Step~1: Segal conditions, good constants, and well-definedness of $\tau_{1,m}^*$.}
By induction on $j$ and iterated pullbacks, the binary-partition condition of \lk{definition.5.3.1}{Definition\nobreakspace 5.3.1\null } is equivalent to the inductive spine condition of \cite[{Proposition~2.5}]{Hau17}, where $[1](u)=\Sigma u$ (\lk{notation.1.1.12}{Notation\nobreakspace 1.1.12\null }).
Hence $\cC_j$ coincides with the $\infty$-category of Segal $\Theta_j$-objects in $\Spa$ (\cite[{Definition~2.4}]{Hau17}).
Because $\Spa$ is an $\infty$-topos, the pair $(\Spa,\Spa)$ is a presentable $\infty$-category with good constants (\cite[{Definition~2.11}]{Hau17}, \cite[{Example~2.12}]{Hau17}).
The reducedness condition of \cite[{Definition~2.14}]{Hau17} is vacuous for $(\Spa,\Spa)$, so \cite[{Proposition~2.15}]{Hau17} implies that $\cC_m$ is a presentable reflective localization of $\PSh(\Theta_m)$, that $\const_m\colon\Spa\hookrightarrow\cC_m$ is fully faithful, and that $(\cC_m,\Spa)$ is a presentable $\infty$-category with good constants.
In particular, $\cR_{1,m}$ is the $\infty$-category of reduced Segal $\Delta$-objects in $(\cC_m,\Spa)$ (\cite[{Definition~2.14}]{Hau17}).

Let $W\in\cC_{m+1}$.
Because $\tau_{1,m}([0],u)=c_0$ for every $u\in\Theta_m$, we have $(\tau_{1,m}^*W)([0])=\const_m(W(c_0))$.
By \cite[{Proposition~2.5}]{Hau17}, we have $(\tau_{1,m}^*W)([1])=W(\Sigma(-))\in\cC_m$, and for every $r\geq2$ and every $u\in\Theta_m$, the spine map
\[
  W([r];u,\ldots,u)\longrightarrow W(\Sigma u)\mathop{\times}_{W(c_0)}\cdots\mathop{\times}_{W(c_0)}W(\Sigma u)
\]
is an equivalence.
Since limits in $\PSh(\Theta_m)$ are computed objectwise and $\cC_m$ is closed under limits in $\PSh(\Theta_m)$, it follows that $(\tau_{1,m}^*W)([r])\in\cC_m$ and $\tau_{1,m}^*W\in\cR_{1,m}$.
Thus precomposition restricts to a functor $\tau_{1,m}^*\colon\cC_{m+1}\to\cR_{1,m}$.

\emph{Step~2: pullback presentation of $\cD_{m+1}$.}
Put $K:=\mathrm{N}(\mathbb{G}_m^{\op})$, and let $\sigma_{m+1}\colon\mathbb{G}_m\hookrightarrow\mathbb{G}_{m+1}$ be the shift $c_r\mapsto c_{r+1}=\Sigma c_r$.
In $\mathbb{G}_{m+1}^{\op}$, the full subcategory on $\{c_1,\ldots,c_{m+1}\}$ is $\sigma_{m+1}(\mathbb{G}_m^{\op})\cong\mathbb{G}_m^{\op}$, and there are no morphisms from $c_0$ to $c_{r+1}$ for $0\leq r\leq m$.
Each $c_{r+1}$ admits two morphisms $\sigma_0^-,\sigma_0^+\colon c_{r+1}\rightrightarrows c_0$ in $\mathbb{G}_{m+1}^{\op}$ (\lk{notation.1.1.10}{Notation\nobreakspace 1.1.10\null }).
Every morphism $c_{r+1}\to c_{r'+1}$ in $\sigma_{m+1}(\mathbb{G}_m^{\op})$ has outer ordinal map $\id_{[1]}$ in $\Theta_{m+1}=\Delta\wr\Theta_m$, so precomposition with it preserves both $\sigma_0^-$ and $\sigma_0^+$.
Hence every nondegenerate simplex of $\mathrm{N}(\mathbb{G}_{m+1}^{\op})$ meeting both $K$ and $c_0$ terminates at $c_0$ along either $\sigma_0^-$ or $\sigma_0^+$, which gives an isomorphism of simplicial sets
\[
  \mathrm{N}(\mathbb{G}_{m+1}^{\op})
  \;\cong\;
  K^{\triangleright}\mathop{\amalg}_{K\amalg\Delta^0}K^{\triangleright},
\]
where $K^{\triangleright}=K\star\Delta^0$ is glued along its base $K$ and its cone vertex $c_0\in\Delta^0$.

In $\mathbb{G}_1\to\Delta$, write $c_0=[0]$ and $c_1=[1]$.
Since $\mathrm{N}(\mathbb{G}_1^{\op})\cong\Delta^1\amalg_{\partial\Delta^1}\Delta^1$ with $0=c_1$ and $1=c_0$, collapsing $\{c_0\}\times K$ to $\Delta^0$ in $\mathrm{N}(\mathbb{G}_1^{\op})\times K$ gives an isomorphism of simplicial sets
\[
  P_m
  \;:=\;
  \bigl(\mathrm{N}(\mathbb{G}_1^{\op})\times K\bigr)\mathop{\amalg}_{\{c_0\}\times K}\Delta^0
  \;\cong\;
  (K\diamond\Delta^0)\mathop{\amalg}_{K\amalg\Delta^0}(K\diamond\Delta^0),
\]
where $K\diamond\Delta^0\cong(K\times\Delta^1)\amalg_{K\times\{1\}}\Delta^0$ is the blunt join (\cite[{Notation~4.6.2.3, \href{https://kerodon.net/tag/01HR}{Tag\nobreakspace 01HR}}]{Lur18}).
Let $\beta_m\colon\mathbb{G}_1\times\mathbb{G}_m\to\mathbb{G}_{m+1}$ be the restriction of $\tau_{1,m}$, which sends $(c_0,c_r)$ to $c_0$ and $(c_1,c_r)$ to $c_{r+1}$.
Its opposite $\beta_m^{\op}$ collapses $\{c_0\}\times K$ to $c_0$ and induces a map $\pi_m\colon P_m\to\mathrm{N}(\mathbb{G}_{m+1}^{\op})$ that acts as the comparison map $c_{K,\Delta^0}\colon K\diamond\Delta^0\to K^{\triangleright}$ on each copy of $K\diamond\Delta^0$ and as the identity on $K\amalg\Delta^0$.
Applying $\Fun(-,\Spa)$ converts each pushout along a monomorphism into a categorical pullback in $\CatInf$ (\cite[{Corollary~4.4.5.3, \href{https://kerodon.net/tag/01F3}{Tag\nobreakspace 01F3}}]{Lur18}, \cite[{Corollary~4.5.3.28, \href{https://kerodon.net/tag/033R}{Tag\nobreakspace 033R}}]{Lur18}).
Since $c_{K,\Delta^0}$ is a categorical equivalence (\cite[{Theorem~4.6.2.8, \href{https://kerodon.net/tag/01HV}{Tag\nobreakspace 01HV}}]{Lur18}), precomposition with $\pi_m$ induces an equivalence of $\infty$-categories
\[
  \pi_m^*\colon\cD_{m+1}\xrightarrow{\ \simeq\ }\Fun(P_m,\Spa)
  \;\simeq\;
  \Spa\mathop{\times}_{\const_{\mathbb{G}_m},\,\cD_m,\,\ev_{c_0}}\Fun(\mathbb{G}_1^{\op},\cD_m)
  =:\cE_{1,m}.
\]

\emph{Step~3: the forgetful functor $Q\colon\cR_{1,m}\to\cE_{1,m}$ and its left adjoint $L$.}
Because $\const_m\colon\Spa\hookrightarrow\cC_m$ is fully faithful (Step~1), the pullback
\[
  \cE_{1,m}^{\mathrm{Seg}}
  \;:=\;
  \Spa\mathop{\times}_{\const_m,\,\cC_m,\,\ev_{c_0}}\Fun(\mathbb{G}_1^{\op},\cC_m)
\]
embeds fully faithfully into $\Fun(\mathbb{G}_1^{\op},\cC_m)$ with essential image the reduced $\mathbb{G}_1$-objects in $(\cC_m,\Spa)$, which is equivalent via $\gamma_1^*\dashv\gamma_{1,*}$ to $\cP_{\mathrm{rSeg}}(\Delta_{\mathrm{i}};\cC_m,\Spa)$ (\cite[{Definition~2.14}]{Hau17}, \cite[{dual of Corollary~7.3.6.15, \href{https://kerodon.net/tag/030S}{Tag\nobreakspace 030S}}]{Lur18}).
Let $Q_1\colon\cR_{1,m}\to\cE_{1,m}^{\mathrm{Seg}}$ be restriction along $\mathbb{G}_1^{\op}\to\Delta^{\op}$.
Since $(\cC_m,\Spa)$ has good constants (Step~1), $Q_1$ admits a left adjoint $L_1=F_1^{\cC_m}\circ\gamma_{1,*}$ (\cite[{Proposition~3.3(i)}]{Hau17}).
Because $R_m\circ\const_m=\const_{\mathbb{G}_m}$, postcomposition with $R_m$ induces a functor $\widetilde{R}_m\colon\cE_{1,m}^{\mathrm{Seg}}\to\cE_{1,m}$ over $\Spa$.
Put $Q:=\widetilde{R}_m\circ Q_1\colon\cR_{1,m}\to\cE_{1,m}$.
Since $\tau_{1,m}\circ(\gamma_1\times\gamma_m)=\gamma_{m+1}\circ\beta_m$, the triangle
\[
  \dg{211}{94.64047pt}{30.84259pt}{26.01378pt}
\]
commutes.

We construct a left adjoint $\widetilde{L}_m$ to $\widetilde{R}_m$.
By \cite[{Proposition~3.3(i)}]{Hau17} for $(\Spa,\Spa)$, the functor $R_m\colon\cC_m\to\cD_m$ admits a left adjoint $F_m\circ\gamma_{m,*}$ with unit $\eta^{(m)}\colon\id_{\cD_m}\to R_mF_m\gamma_{m,*}$.
Let $X=(U,\,s_Y,t_Y\colon Y\rightrightarrows\const_{\mathbb{G}_m}(U))$ be an object of $\cE_{1,m}$.
Since $\const_{\mathbb{G}_m}(U)=R_m(\const_m(U))$, transposing $s_Y$ and $t_Y$ under $(F_m\circ\gamma_{m,*})\dashv R_m$ gives maps $\tilde{s}_Y,\tilde{t}_Y\colon F_m\overline{Y}\rightrightarrows\const_m(U)$ in $\cC_m$.
Put $\widetilde{L}_m(X):=(U,\,\tilde{s}_Y,\tilde{t}_Y\colon F_m\overline{Y}\rightrightarrows\const_m(U))\in\cE_{1,m}^{\mathrm{Seg}}$, with the induced morphism $\nu_X=(\id_U,\eta^{(m)}_Y)\colon X\to\widetilde{R}_m(\widetilde{L}_m(X))$ in $\cE_{1,m}$.

For every $\infty$-category $\cM$, the pushout $\mathrm{N}(\mathbb{G}_1^{\op})\cong\Delta^1\amalg_{\partial\Delta^1}\Delta^1$ gives a pullback $\Fun(\mathbb{G}_1^{\op},\cM)\simeq\Fun(\Delta^1,\cM)\times_{\cM\times\cM}\Fun(\Delta^1,\cM)$ (\cite[{Corollary~4.4.5.3, \href{https://kerodon.net/tag/01F3}{Tag\nobreakspace 01F3}}]{Lur18}, \cite[{Corollary~4.5.3.28, \href{https://kerodon.net/tag/033R}{Tag\nobreakspace 033R}}]{Lur18}).
In $\Fun(\Delta^1,\cM)$, for all arrows $\alpha\colon A_1\to A_0$ and $\beta\colon B_1\to B_0$, the fibre of $\Map_{\Fun(\Delta^1,\cM)}(\alpha,\beta)\to\Map_{\cM}(A_0,B_0)$ over $g\colon A_0\to B_0$ is $\Map_{\cM}(A_1,B_1)\times_{\beta_*,\Map_{\cM}(A_1,B_0)}\{g\circ\alpha\}$.
Hence for all objects $A=(A_0,\,s_A,t_A\colon A_1\rightrightarrows A_0)$ and $B=(B_0,\,s_B,t_B\colon B_1\rightrightarrows B_0)$ of $\Fun(\mathbb{G}_1^{\op},\cM)$ and every $g\colon A_0\to B_0$ in $\cM$, the fibre of $\Map_{\Fun(\mathbb{G}_1^{\op},\cM)}(A,B)\to\Map_{\cM}(A_0,B_0)$ over $g$ is
\[
  \Map_{\cM}(A_1,B_1)\mathop{\times}_{((s_B)_*,(t_B)_*),\,\Map_{\cM}(A_1,B_0)^{\times 2}}\{(g\circ s_A,\,g\circ t_A)\}.
\]
Let $Z=(V,\,s_Z,t_Z\colon Z_1\rightrightarrows\const_m(V))$ be an object of $\cE_{1,m}^{\mathrm{Seg}}$.
The composite map
\[
  \Map_{\cE_{1,m}^{\mathrm{Seg}}}(\widetilde{L}_m(X),Z)
  \xrightarrow{\ \widetilde{R}_m\ }
  \Map_{\cE_{1,m}}\bigl(\widetilde{R}_m(\widetilde{L}_m(X)),\widetilde{R}_m(Z)\bigr)
  \xrightarrow{\ \circ\nu_X\ }
  \Map_{\cE_{1,m}}(X,\widetilde{R}_m(Z))
\]
lies over $\Map_{\Spa}(U,V)$.
Over every $f_0\colon U\to V$ in $\Spa$, applying the fibre formula to $\cM=\cC_m$ and $\cM=\cD_m$ identifies the induced map on fibres with the map on pullbacks induced by the adjunction equivalences
\[
  \Map_{\cC_m}(F_m\overline{Y},Z_1)\xrightarrow{\ \simeq\ }\Map_{\cD_m}(Y,R_mZ_1),
  \qquad
  \Map_{\cC_m}(F_m\overline{Y},\const_m(V))^{\times 2}\xrightarrow{\ \simeq\ }\Map_{\cD_m}(Y,\const_{\mathbb{G}_m}(V))^{\times 2},
\]
which carry $(\const_m(f_0)\circ\tilde{s}_Y,\,\const_m(f_0)\circ\tilde{t}_Y)$ to $(\const_{\mathbb{G}_m}(f_0)\circ s_Y,\,\const_{\mathbb{G}_m}(f_0)\circ t_Y)$ by naturality of $(F_m\circ\gamma_{m,*})\dashv R_m$.
Hence every fibre map is an equivalence, so $\widetilde{R}_m$ admits a left adjoint $\widetilde{L}_m$ sending $X$ to $(U,\,\tilde{s}_Y,\tilde{t}_Y\colon F_m\overline{Y}\rightrightarrows\const_m(U))$ with unit $\nu_X$ (\cite[{Proposition~6.2.6.1, \href{https://kerodon.net/tag/02FV}{Tag\nobreakspace 02FV}}]{Lur18}).
Composing yields the left adjoint $L:=L_1\circ\widetilde{L}_m$ to $Q$.

\emph{Step~4: conservativity of $Q$ and $Q$-split geometric realizations.}
Let $\alpha\colon Z\to Z'$ be a morphism in $\cR_{1,m}$ such that $Q(\alpha)$ is an equivalence in $\cE_{1,m}$.
Then $\alpha([0])(c_0)$ is an equivalence in $\Spa$, so $\alpha([0])$ is an equivalence in $\cC_m$ because $\const_m\colon\Spa\hookrightarrow\cC_m$ is fully faithful with left inverse $\ev_{c_0}$.
Moreover $R_m(\alpha([1]))$ is an equivalence in $\cD_m$.
Since $R_m$ is monadic (\cite[{Proposition~3.3(ii)}]{Hau17}), it is conservative (\lk{proposition.A.7.3}{Proposition\nobreakspace A.7.3\null }), so $\alpha([1])$ is an equivalence in $\cC_m$.
By the Segal condition in $\cR_{1,m}$, the map $\alpha([r])$ is an equivalence in $\cC_m$ for every $r\geq2$, so $\alpha$ is an equivalence (\lk{proposition.A.1.6}{Proposition\nobreakspace A.1.6\null }).
Hence $Q$ is conservative.

Now let $Z_\bullet\colon\Delta^{\op}\to\cR_{1,m}$ be a $Q$-split simplicial object, so $Q(Z_\bullet)$ extends to a split augmented simplicial object $W_+\colon\Delta_{-\infty}^{\op}\to\cE_{1,m}$ (\cite[{Definition~4.7.2.2, p.~677}]{Lur17}) with $W_+([-1])=(U_{-1},\,Y_{-1}\rightrightarrows\const_{\mathbb{G}_m}(U_{-1}))$.
Let $Z:=\abs{Z_\bullet}$ be the geometric realization of $Z_\bullet$ in $\Fun(\Delta^{\op},\PSh(\Theta_m))$, computed degreewise in $\PSh(\Theta_m)$.
Put $U_\bullet:=\pr_\Spa(Q(Z_\bullet))\colon\Delta^{\op}\to\Spa$.
Because $\const_m\colon\Spa\hookrightarrow\cC_m$ is fully faithful with left inverse $\ev_{c_0}$, we have $Z_\bullet([0])\simeq\const_m(U_\bullet)$ in $\Fun(\Delta^{\op},\PSh(\Theta_m))$.
Since $U_\bullet$ is split with augmentation $U_{-1}$, we obtain $Z([0])\simeq\const_m(U_{-1})\in\cC_m$ (\cite[{Remark~4.7.2.4, p.~678}]{Lur17}).

For every $r\geq0$, define $\Phi_r\colon\cE_{1,m}\to\PSh(\Theta_{m,\mathrm{i}})$ as the composite
\[
  \cE_{1,m}
  \xrightarrow{\ \pr_2\ }\Fun(\mathbb{G}_1^{\op},\cD_m)
  \xrightarrow{\ (\gamma_{m,*})_*\ }\Fun(\mathbb{G}_1^{\op},\PSh(\Theta_{m,\mathrm{i}}))
  \xrightarrow{\ \gamma_{1,*}\ }\Fun(\Delta_{\mathrm{i}}^{\op},\PSh(\Theta_{m,\mathrm{i}}))
  \xrightarrow{\ \ev_{[r]}\ }\PSh(\Theta_{m,\mathrm{i}}).
\]
Every $A\in\cC_m$ satisfies $i_m^*A\simeq\gamma_{m,*}(R_mA)$ naturally, and $i_m^*\colon\cC_m\to\PSh(\Theta_{m,\mathrm{i}})$ preserves limits and hence commutes with $\gamma_{1,*}$.
The Segal condition in $\cR_{1,m}$ therefore yields a natural equivalence $i_m^*\circ\ev_{[r]}\simeq\Phi_r\circ Q$ of functors $\cR_{1,m}\to\PSh(\Theta_{m,\mathrm{i}})$ for every $r\geq0$.
Because $i_m^*\colon\PSh(\Theta_m)\to\PSh(\Theta_{m,\mathrm{i}})$ is a left adjoint and $\Phi_r\circ W_+$ is a split augmented simplicial object extending $i_m^*(Z_\bullet([r]))$, \cite[{Remark~4.7.2.4, p.~678}]{Lur17} gives equivalences
\[
  i_m^*(Z([r]))
  \;\simeq\;
  \abs{i_m^*(Z_\bullet([r]))}
  \;\simeq\;
  \abs{\Phi_r(Q(Z_\bullet))}
  \;\simeq\;
  \Phi_r(W_+([-1]))
\]
for every $r\geq0$, natural with respect to the spine maps of $\Delta_{\mathrm{i}}$.
For $r=1$, this yields $i_m^*(Z([1]))\simeq\gamma_{m,*}(Y_{-1})$, so $Z([1])\in\cC_m$ and $R_m(Z([1]))\simeq Y_{-1}$.
For $r=0$ and every $u\in\Theta_{m,\mathrm{i}}$, the category $\mathbb{G}_{m/u}$ is weakly contractible (\cite[{Corollary~2.9}]{Hau17}), so $\gamma_{m,*}(\const_{\mathbb{G}_m}(U_{-1}))(u)\simeq\lim_{\mathbb{G}_{m/u}^{\op}}\const_{\mathbb{G}_m}(U_{-1})\simeq U_{-1}$; hence $\Phi_0(W_+([-1]))\simeq i_m^*(\const_m(U_{-1}))\simeq i_m^*(Z([0]))$.
For $r\geq2$, since $i_m^*$ preserves limits, applying $i_m^*$ carries the spine map $Z([r])\to Z([1])\times_{Z([0])}\cdots\times_{Z([0])}Z([1])$ to the spine equivalence $\Phi_r(W_+([-1]))\xrightarrow{\simeq}\Phi_1(W_+([-1]))\times_{\Phi_0(W_+([-1]))}\cdots\times_{\Phi_0(W_+([-1]))}\Phi_1(W_+([-1]))$.
Since $i_m\colon\Theta_{m,\mathrm{i}}\to\Theta_m$ is bijective on objects, $i_m^*$ is conservative (\lk{proposition.A.1.6}{Proposition\nobreakspace A.1.6\null }), so the spine map is an equivalence in $\PSh(\Theta_m)$.
As $\cC_m$ is closed under limits in $\PSh(\Theta_m)$, we obtain $Z([r])\in\cC_m$ for all $r\geq2$ and hence $Z\in\cR_{1,m}$.
Thus $Z$ is the geometric realization of $Z_\bullet$ in $\cR_{1,m}$.
The induced morphism $W_+([-1])\to Q(Z)$ in $\cE_{1,m}$ is an equivalence on $\Spa$ and at $c_1\in\mathbb{G}_1^{\op}$, hence an equivalence in $\cE_{1,m}$ (\lk{proposition.A.1.6}{Proposition\nobreakspace A.1.6\null }).
Therefore $Q$ preserves the geometric realization of $Z_\bullet$.

\emph{Step~5: explicit left Kan extension formulas for $F_j\circ\gamma_{j,*}$ and $L_1$.}
We first record two properties of $\overline{Z}=\gamma_{j,*}Z$ for every $j\geq1$ and every $Z\in\cD_j$, writing $U:=Z(c_0)$ and $Y:=\sigma_j^*Z\in\cD_{j-1}$:
\begin{enumerate}[label=\textup{(\alph*)}]
  \item For every $u\in\Theta_{j-1}$, the functor $\iota_u\colon\mathbb{G}_{j-1/u}^{\op}\hookrightarrow(\mathbb{G}_{j/\Sigma u})^{\op}$ induced by $\Sigma$ is initial.
  Indeed, for each positive cell $\Sigma\alpha\in\mathbb{G}_{j-1/u}^{\op}$, the comma category $(\iota_u\downarrow\Sigma\alpha)$ is $(\mathbb{G}_{j-1/u}^{\op})_{/\Sigma\alpha}$ with terminal object $\id_{\Sigma\alpha}$, whereas for each of the two $0$-cells $s,t\colon c_0\to\Sigma u$, every object of $\mathbb{G}_{j-1/u}^{\op}$ admits a unique morphism to $s$ via $\sigma_0^-$ and to $t$ via $\sigma_0^+$, so $(\iota_u\downarrow s)\cong(\iota_u\downarrow t)\cong\mathbb{G}_{j-1/u}^{\op}$, which is weakly contractible (\cite[{Corollary~2.9}]{Hau17}).
  By \lk{section*.3053}{Proposition\nobreakspace A.1.3\null \nobreakspace\textup{{\textup  {(ii)}}\null }}, $\iota_u$ is initial, so the canonical morphism $\Sigma^*\overline{Z}\to\overline{Y}$ in $\PSh(\Theta_{j-1,\mathrm{i}})$ is an equivalence at every $u\in\Theta_{j-1}$ (\lk{proposition.A.1.6}{Proposition\nobreakspace A.1.6\null }).
  \item For every $I=([r];u_1,\ldots,u_r)\in\Theta_j$ with $r\geq1$, every positive cell of $I$ factors uniquely through a unique inert edge inclusion $\Sigma u_a\inertto I$, and consecutive edge subdiagrams intersect in the single $0$-cell $\{a\}\colon c_0\to I$, which has no nonidentity outgoing morphisms in $(\mathbb{G}_{j/I})^{\op}$.
  Hence $\mathrm{N}((\mathbb{G}_{j/I})^{\op})\cong\mathrm{N}((\mathbb{G}_{j/\Sigma u_1})^{\op})\amalg_{\{1\}}\cdots\amalg_{\{r-1\}}\mathrm{N}((\mathbb{G}_{j/\Sigma u_r})^{\op})$ as an iterated pushout along monomorphisms of simplicial sets.
  By the dual of \lk{proposition.A.1.7}{Proposition\nobreakspace A.1.7\null }, the spine map $\overline{Z}(I)\to\overline{Z}(\Sigma u_1)\times_U\cdots\times_U\overline{Z}(\Sigma u_r)$ is an equivalence; for $r=0$, the empty fibre product over $U$ is $U=\overline{Z}(c_0)$.
\end{enumerate}

For every $j\geq0$ and $H\in\PSh(\Theta_{j,\mathrm{i}})$, let $\tilde{\eta}\colon H\to i_j^*i_{j,!}H$ be the unit of the left Kan extension adjunction $i_{j,!}\dashv i_j^*$ (\cite[{Corollary~7.3.6.4, \href{https://kerodon.net/tag/030C}{Tag\nobreakspace 030C}}]{Lur18}).
By \cite[{Lemma~3.4}]{Hau17}, we have $(i_{j,!}H)(I')\simeq\coprod_{(f\colon I'\to I)\in\mathrm{Act}_j(I')}H(I)$, where the $f$-summand inclusion $\mathrm{in}_f$ is the pointwise colimit leg $(i_{j,!}H)(f)\circ\tilde{\eta}_I$.
For every morphism $q\colon I''\to I'$ in $\Theta_j$ with active--inert factorization $f\circ q=\xi\circ h$, naturality of $\tilde{\eta}$ on the inert map $\xi$ gives $(i_{j,!}H)(q)\circ\mathrm{in}_f\simeq\mathrm{in}_h\circ H(\xi)$.

We now prove by induction on $j\geq0$ that for every $Z\in\cD_j$, the left Kan extension $i_{j,!}\overline{Z}$ lies in $\cC_j$, so that $F_j\overline{Z}\simeq i_{j,!}\overline{Z}$, and that for $j\geq1$ the comparison map $\psi_Z$ constructed below is an equivalence in $\PSh(\Theta_{j-1})$.
For $j=0$, we have $\Theta_{0,\mathrm{i}}=\Theta_0=\ast$ and $i_{0,!}=\id_\Spa$.
Let $j\geq1$, let $Z\in\cD_j$, put $U:=Z(c_0)$ and $Y:=\sigma_j^*Z$, and write $\tilde{\eta}$ and $\tilde{\eta}^{(j-1)}$ for the units of $i_{j,!}\dashv i_j^*$ at $\overline{Z}$ and of $i_{j-1,!}\dashv i_{j-1}^*$ at $\overline{Y}$.
Since $\mathrm{Act}_j(c_0)=\{\id_{c_0}\}$, the unit component $\tilde{\eta}_{c_0}\colon U=\overline{Z}(c_0)\to(i_{j,!}\overline{Z})(c_0)$ is an equivalence, and we identify $(i_{j,!}\overline{Z})(c_0)$ with $U$ via $\tilde{\eta}_{c_0}$.
For $I=([r];u_1,\ldots,u_r)\in\Theta_j$ with $r\geq1$ and inert spine inclusions $\iota_a\colon\Sigma u_a\inertto I$ ($1\leq a\leq r$), every active map $f\colon I\to J$ in $\Theta_j$ corresponds bijectively to active maps $f_a\colon\Sigma u_a\to J_a$ ($1\leq a\leq r$) with $J=J_1\amalg_{c_0}\cdots\amalg_{c_0}J_r$ and active--inert factorizations $f\circ\iota_a=\xi_a\circ f_a$ (\cite[{Definition~2.2}]{Hau17}).
By~\textup{(b)}, the maps $\overline{Z}(\xi_a)$ induce an equivalence $\overline{Z}(J)\xrightarrow{\simeq}\overline{Z}(J_1)\times_U\cdots\times_U\overline{Z}(J_r)$.
By universality of coproducts over $U$ in $\Spa$ (\cite[{Lemma~2.16}]{Hau17}), the spine map
\begin{equation}\label{eq:nerve-hau17-outer-spine}
  (i_{j,!}\overline{Z})(I)
  \xrightarrow{\ \simeq\ }
  (i_{j,!}\overline{Z})(\Sigma u_1)\mathop{\times}_U\cdots\mathop{\times}_U(i_{j,!}\overline{Z})(\Sigma u_r)
\end{equation}
is an equivalence.

Let $\beta_1\colon i_{j-1,!}\overline{Y}\to\Sigma^*(i_{j,!}\overline{Z})$ be the morphism in $\PSh(\Theta_{j-1})$ adjoint under $i_{j-1,!}\dashv i_{j-1}^*$ to the composite $\overline{Y}\xleftarrow{\simeq}\Sigma^*\overline{Z}\xrightarrow{\Sigma^*(\tilde{\eta})}i_{j-1}^*\Sigma^*(i_{j,!}\overline{Z})$ from~\textup{(a)}.
Let $\tilde{s}_Y,\tilde{t}_Y\colon i_{j-1,!}\overline{Y}\rightrightarrows\const_{j-1}(U)$ be adjoint under $i_{j-1,!}\dashv i_{j-1}^*$ to the endpoint maps $\overline{Y}\xleftarrow{\simeq}\Sigma^*\overline{Z}\rightrightarrows i_{j-1}^*\const_{j-1}(U)$ induced by $d^1,d^0\colon c_0\rightrightarrows\Sigma(-)$.
Naturality of $\tilde{\eta}$ on $d^1$ and $d^0$ identifies the two composites of $\beta_1$ with the endpoint maps of $\Sigma^*(i_{j,!}\overline{Z})$ with $\tilde{s}_Y$ and $\tilde{t}_Y$.
For every $u\in\Theta_{j-1}$ and every active map $v\colon u\to w$ in $\Theta_{j-1}$, naturality of $\beta_1$ on $v$ yields
\[
  (\beta_1)_u\circ\mathrm{in}_v
  \;=\;
  (\beta_1)_u\circ(i_{j-1,!}\overline{Y})(v)\circ\tilde{\eta}^{(j-1)}_w
  \;\simeq\;
  (i_{j,!}\overline{Z})(\Sigma v)\circ\tilde{\eta}_{\Sigma w}
  \;=\;
  \mathrm{in}_{\Sigma v}
\]
on $\overline{Y}(w)\simeq\overline{Z}(\Sigma w)$, and naturality of $\tilde{s}_Y,\tilde{t}_Y$ on $v$ identifies their restrictions to the $v$-summand with $\overline{Z}(d^1),\overline{Z}(d^0)\colon\overline{Z}(\Sigma w)\rightrightarrows U$.

For each $p\geq0$, write $\delta_p\colon[1]\to[p]$ for the unique active map in $\Delta$.
For $p=0$, define $\psi_{Z,0}\colon\const_{j-1}(U)\to\Sigma^*(i_{j,!}\overline{Z})$ to be the composite $(\tau_{1,j-1}^*i_{j,!}\overline{Z})(\delta_0)\circ\const_{j-1}(\tilde{\eta}_{c_0})$.
For $p\geq1$, the natural spine map $(\tau_{1,j-1}^*i_{j,!}\overline{Z})([p])\to(\Sigma^*(i_{j,!}\overline{Z}))^{\times_{\const_{j-1}(U)}p}$ is an equivalence in $\PSh(\Theta_{j-1})$ by~\lk{equation.A.7}{Equation\nobreakspace A.7\null } and \lk{proposition.A.1.6}{Proposition\nobreakspace A.1.6\null }, and we define $\psi_{Z,p}\colon(i_{j-1,!}\overline{Y})^{\times_{\const_{j-1}(U)}p}\to\Sigma^*(i_{j,!}\overline{Z})$ as the composite
\[
  (i_{j-1,!}\overline{Y})^{\times_{\const_{j-1}(U)}p}
  \xrightarrow{\ \beta_1^{\times_{\const_{j-1}(U)}p}\ }
  \bigl(\Sigma^*(i_{j,!}\overline{Z})\bigr)^{\times_{\const_{j-1}(U)}p}
  \xleftarrow{\ \simeq\ }
  (\tau_{1,j-1}^*i_{j,!}\overline{Z})([p])
  \xrightarrow{\ (\tau_{1,j-1}^*i_{j,!}\overline{Z})(\delta_p)\ }
  \Sigma^*(i_{j,!}\overline{Z}).
\]
Let $\psi_Z:=\coprod_{p\geq0}\psi_{Z,p}\colon\coprod_{p\geq0}(i_{j-1,!}\overline{Y})^{\times_{\const_{j-1}(U)}p}\to\Sigma^*(i_{j,!}\overline{Z})$.
Fix $u\in\Theta_{j-1}$.
By \cite[{Lemma~2.16}]{Hau17} and~\textup{(b)}, the value of the domain of $\psi_Z$ at $u$ is the coproduct over $p\geq0$ and $(v_1,\ldots,v_p)\in\mathrm{Act}_{j-1}(u)^p$ of $\overline{Z}([p];w_1,\ldots,w_p)\simeq\overline{Z}(\Sigma w_1)\times_U\cdots\times_U\overline{Z}(\Sigma w_p)$, where $w_a$ is the codomain of $v_a$ and the $p=0$ summand is $U=\overline{Z}(c_0)$.
For $p=0$, the map $(\psi_{Z,0})_u$ is $(i_{j,!}\overline{Z})(\Sigma u\to c_0)\circ\tilde{\eta}_{c_0}=\mathrm{in}_{\Sigma u\to c_0}$.
For $p\geq1$ and active maps $v_a\colon u\to w_a$ ($1\leq a\leq p$), set $g:=(\id_{[p]};v_1,\ldots,v_p)\colon([p];u,\ldots,u)\to([p];w_1,\ldots,w_p)$ and $f:=g\circ\tau_{1,j-1}(\delta_p,\id_u)\colon\Sigma u\to([p];w_1,\ldots,w_p)$.
Because $(\beta_1)_u\circ\mathrm{in}_{v_a}\simeq(i_{j,!}\overline{Z})(\Sigma v_a)\circ\tilde{\eta}_{\Sigma w_a}$ and $\tilde{\eta}$ is natural on the inert spine inclusions, the spine equivalences~\textup{(b)} and~\lk{equation.A.7}{Equation\nobreakspace A.7\null } identify the restriction of $\beta_1^{\times_U p}$ to the $(v_1,\ldots,v_p)$-summand with $(i_{j,!}\overline{Z})(g)\circ\tilde{\eta}_{([p];w_1,\ldots,w_p)}$.
Composing with $(i_{j,!}\overline{Z})(\tau_{1,j-1}(\delta_p,\id_u))$ therefore carries this summand by $(i_{j,!}\overline{Z})(f)\circ\tilde{\eta}_{([p];w_1,\ldots,w_p)}=\mathrm{in}_f$.
Since $(p;v_1,\ldots,v_p)\mapsto f$ is a bijection from $\coprod_{p\geq0}\mathrm{Act}_{j-1}(u)^p$ onto $\mathrm{Act}_j(\Sigma u)$ (\cite[{Definition~2.2}]{Hau17}), $(\psi_Z)_u$ is an equivalence for every $u\in\Theta_{j-1}$, so $\psi_Z$ is an equivalence in $\PSh(\Theta_{j-1})$ (\lk{proposition.A.1.6}{Proposition\nobreakspace A.1.6\null }).

By the induction hypothesis, $i_{j-1,!}\overline{Y}$ lies in $\cC_{j-1}$.
Since $\const_{j-1}(U)\in\cC_{j-1}$ (\cite[{Proposition~2.15(ii)}]{Hau17}) and $\cC_{j-1}$ is closed in $\PSh(\Theta_{j-1})$ under limits and under coproducts (\cite[{Lemma~2.17}]{Hau17}), the domain of $\psi_Z$ lies in $\cC_{j-1}$, and hence so does $\Sigma^*(i_{j,!}\overline{Z})$.
Together with~\lk{equation.A.7}{Equation\nobreakspace A.7\null }, \cite[{Proposition~2.5}]{Hau17} implies that $i_{j,!}\overline{Z}\in\cC_j$.
This completes the induction.

For every $W=(U,\,A\rightrightarrows\const_m(U))\in\cE_{1,m}^{\mathrm{Seg}}$, the same active-morphism calculation on $\Delta$ using \cite[{Lemma~3.4}]{Hau17} and \cite[{Lemma~2.16}]{Hau17} for $(\cC_m,\Spa)$ shows that the left Kan extension $i_{1,!}(\gamma_{1,*}W)\in\Fun(\Delta^{\op},\cC_m)$ has value $\const_m(U)$ at $[0]$ and value
\[
  \coprod_{p_1,\ldots,p_r\geq0}A^{\times_{\const_m(U)}(p_1+\cdots+p_r)}
  \;\simeq\;
  \Bigl(\coprod_{p\geq0}A^{\times_{\const_m(U)}p}\Bigr)^{\times_{\const_m(U)}r}
\]
at $[r]$ for $r\geq1$.
Hence $i_{1,!}(\gamma_{1,*}W)$ lies in $\cR_{1,m}$, and therefore $L_1(W)\simeq i_{1,!}(\gamma_{1,*}W)$.

\emph{Step~6: comparison of free objects and completion of the $k=1$ case.}
Let $X\in\cD_{m+1}$, identified under $\pi_m^*$ with $(U,\,s_Y,t_Y\colon Y\rightrightarrows\const_{\mathbb{G}_m}(U))$, where $U=X(c_0)$ and $Y=\sigma_{m+1}^*X$.
Let $\alpha_X\colon L(X)\to\tau_{1,m}^*F_{m+1}\overline{X}$ be the morphism in $\cR_{1,m}$ adjoint under $L\dashv Q$ to the unit $\eta_X^{(m+1)}\colon X\to R_{m+1}(F_{m+1}\overline{X})\simeq Q(\tau_{1,m}^*F_{m+1}\overline{X})$, and let $\beta_X\colon\widetilde{L}_m(X)\to Q_1(\tau_{1,m}^*F_{m+1}\overline{X})$ be its intermediate transpose under $\widetilde{L}_m\dashv\widetilde{R}_m$.
By Step~5, we have $F_{m+1}\overline{X}\simeq i_{m+1,!}\overline{X}$, $F_m\overline{Y}\simeq i_{m,!}\overline{Y}$, and $L(X)\simeq i_{1,!}(\gamma_{1,*}\widetilde{L}_m(X))$.
Write $\tilde{\eta}$ and $\tilde{\eta}^{(1)}$ for the units of $i_{m+1,!}\dashv i_{m+1}^*$ at $\overline{X}$ and of $i_{1,!}\dashv i_1^*$ at $\gamma_{1,*}\widetilde{L}_m(X)$.

At $[0]$, the map $(\alpha_X)_{[0]}$ is $\const_m(\tilde{\eta}_{c_0})\colon\const_m(U)\to\const_m((i_{m+1,!}\overline{X})(c_0))$, which is an equivalence because $\mathrm{Act}_{m+1}(c_0)=\{\id_{c_0}\}$.
At $c_1$, the $\cC_m$-component $\beta_{X,1}\colon i_{m,!}\overline{Y}\to\Sigma^*(i_{m+1,!}\overline{X})$ of $\beta_X$ agrees with the map $\beta_1$ of Step~5 for $j=m+1$ and $Z=X$, because both restrict on $\mathbb{G}_m^{\op}$ to $\sigma_{m+1}^*(\eta_X^{(m+1)})$, and likewise the endpoint maps $\tilde{s}_Y,\tilde{t}_Y$ of Step~3 agree with those of Step~5 because both restrict on $\mathbb{G}_m^{\op}$ to $s_Y,t_Y$.
Under $i_{1,!}\dashv i_1^*$, the morphism $\alpha_X$ is adjoint to $\gamma_{1,*}(\beta_X)\colon\gamma_{1,*}\widetilde{L}_m(X)\to i_1^*(\tau_{1,m}^*i_{m+1,!}\overline{X})$.
At $[1]$, the coproduct $L(X)([1])\simeq\coprod_{p\geq0}(i_{m,!}\overline{Y})^{\times_{\const_m(U)}p}$ in $\cC_m$ is also a coproduct in $\PSh(\Theta_m)$ (\cite[{Lemma~2.17}]{Hau17}), with $p$-th summand inclusion $\mathrm{in}_{\delta_p}=L(X)(\delta_p)\circ\tilde{\eta}^{(1)}_{[p]}$.
Naturality of $\alpha_X$ on $\delta_p\colon[1]\to[p]$ gives
\[
  (\alpha_X)_{[1]}\circ\mathrm{in}_{\delta_p}
  \;\simeq\;
  (\tau_{1,m}^*i_{m+1,!}\overline{X})(\delta_p)\circ(\alpha_X)_{[p]}\circ\tilde{\eta}^{(1)}_{[p]}
  \;\simeq\;
  (\tau_{1,m}^*i_{m+1,!}\overline{X})(\delta_p)\circ\gamma_{1,*}(\beta_X)_{[p]},
\]
which coincides with $\psi_{X,p}$ from Step~5.
Hence $(\alpha_X)_{[1]}$ identifies in $\PSh(\Theta_m)$ with the equivalence $\psi_X$ of Step~5.
Since both $(\alpha_X)_{[0]}$ and $(\alpha_X)_{[1]}$ are equivalences in $\cC_m$, the morphism $Q(\alpha_X)$ is an equivalence in $\cE_{1,m}$, and therefore $\alpha_X$ is an equivalence in $\cR_{1,m}$ by Step~4.

By \cite[{Proposition~3.3(i)--(ii)}]{Hau17} (with \lk{proposition.A.7.3}{Proposition\nobreakspace A.7.3\null }) and Steps~3--4, both $R_{m+1}$ and $Q$ are conservative, admit left adjoints, and create and preserve geometric realizations of split simplicial objects.
Applying \cite[{Corollary~4.7.3.16, p.~689}]{Lur17} to the triangle of Step~3 therefore proves that $\tau_{1,m}^*\colon\cC_{m+1}\to\cR_{1,m}$ is an equivalence.

\emph{Step~7: induction on $k\geq0$.}
We prove by induction on $k\geq0$ that $\tau_{k,m}^*\colon\cC_{m+k}\to\cR_{k,m}$ is an equivalence for every $m\geq0$.
For $k=0$, we have $\tau_{0,m}=\id_{\Theta_m}$ and $\cR_{0,m}=\cC_m$, so $\tau_{0,m}^*=\id_{\cC_m}$.
Let $k\geq1$, and assume that $\tau_{k-1,m}^*\colon\cC_{m+k-1}\to\cR_{k-1,m}$ is an equivalence.
As an equivalence, $\tau_{k-1,m}^*$ preserves and reflects finite limits, and precomposition with $\tau_{k-1,m}$ carries constant presheaves on $\Theta_{m+k-1}$ to constant presheaves on $\Delta^{\times(k-1)}\times\Theta_m$ with the same value.
Postcomposition with $\tau_{k-1,m}^*$ therefore induces an equivalence $(\id_\Delta\times\tau_{k-1,m})^*\colon\cR_{1,m+k-1}\xrightarrow{\simeq}\cR_{k,m}$.
Composing with the equivalence $\tau_{1,m+k-1}^*\colon\cC_{m+k}\xrightarrow{\simeq}\cR_{1,m+k-1}$ from Step~6 gives
\[
  \tau_{k,m}^*
  \;=\;
  (\id_\Delta\times\tau_{k-1,m})^*\circ\tau_{1,m+k-1}^*\colon
  \cC_{m+k}\xrightarrow{\ \simeq\ }\cR_{k,m}.
\]
The restriction functor points from $\cC_{m+k}$ to $\cR_{k,m}$, opposite to the typographical arrow printed in \cite[{Corollary~4.2}]{Hau17}.
\end{proof}

\begin{proposition}[Autoequivalences of $\Catn{n}$, {cf.\ \cite[{Proposition~10.3}]{BSP21}}]
\label{src:opmol-bsp21-autoequivalences}
Let $n\geq0$, and let $f\colon\Gaunt_n^\omega\hookrightarrow\Catn{n}$ be the embedding of the category of compact gaunt strict $n$-categories (\lk{convention.1.1.7}{Convention\nobreakspace 1.1.7\null }).
The functor $f$ is dense, and for every cocomplete $\infty$-category $\mathcal E$, restriction along $f$ is fully faithful on the full subcategory of $\Fun(\Catn{n},\mathcal E)$ of colimit-preserving functors.

For $U\subseteq\{1,\ldots,n\}$, let $R_U$ be the strict cell reversal that exchanges sources and targets of $k$-cells for $k\in U$.
In the full subcategories of endofunctors on the autoequivalences, restriction along $f$ and $U\mapsto R_U$ give equivalences
\[
  \Aut(\Catn{n})\xrightarrow{\ \simeq\ }\Aut(\Gaunt_n^\omega)\xleftarrow{\ \simeq\ }(\Z/2)^n,
\]
where the group $(\Z/2)^n$ is discrete.
\end{proposition}
\begin{proof}[prf:opmol-bsp21-autoequivalences]
\emph{Step~1: restriction along $f$ is fully faithful on colimit-preserving functors.}
The functor $f$ is dense by \cite[{Axiom~C.1}]{BSP21}.
Hence this is \cite[{Lemma~9.2}]{BSP21}.

\emph{Step~2: restriction along $f$ gives a fully faithful functor $\Aut(\Catn{n})\to\Aut(\Gaunt_n^\omega)$.}
An autoequivalence of $\Catn{n}$ preserves the $0$-truncated objects, which form the category $\Gaunt_n$ (\lk{theorem.A.3.10}{Theorem\nobreakspace A.3.10\null }), and hence the compact objects of $\Gaunt_n$.
Since $f$ is fully faithful, the assertion follows from Step~1 for $\mathcal E=\Catn{n}$.

\emph{Step~3: every $R_U$ is the restriction of an autoequivalence of $\Catn{n}$.}
It suffices to treat $U=\{j\}$.
By \lk{theorem.A.3.6}{Theorem\nobreakspace A.3.6\null }, it suffices to find an autoequivalence of the category of reduced complete $n$-fold Segal spaces that carries $\nu(A)$ to $\nu(R_{\{j\}}A)$, naturally in $A$.
Let $\rho$ be the involution of $\Delta$ that fixes every object and sends $\alpha\colon[a]\to[b]$ to $t\mapsto b-\alpha(a-t)$.
Precomposition with $\rho$ in coordinate $j$ preserves reduced objects because $\rho$ fixes $[0]$.
It replaces the Segal spaces in coordinate $j$ by their opposites.
The opposite of a complete Segal space is complete because $J^{\op}\cong J$ (\lk{proposition.A.3.12}{Proposition\nobreakspace A.3.12\null }).
For $j=1$, reversing the sequences $x_0,\ldots,x_m$ in \lk{definition.1.1.15}{Definition\nobreakspace 1.1.15\null } gives the isomorphism with $\nu(R_{\{1\}}A)$.
For $j>1$, the same argument applies in coordinate $j-1$ to the hom-categories.

\emph{Step~4: every autoequivalence of $\Gaunt_n^\omega$ is isomorphic to some $R_U$.}
Since $\Gaunt_n$ is the category of ind-objects of $\Gaunt_n^\omega$ \cite[{Remark~3.6}]{BSP21}, the autoequivalence extends to an autoequivalence $F$ of $\Gaunt_n$.
On the full subcategory of globes, $F$ is isomorphic to some $R_U$ \cite[{Lemma~4.8}]{BSP21}, \cite[{Proposition~4.7}]{BSP21}.
Put $E=R_UF$, and let $u_k\colon c_k\to E(c_k)$ be isomorphisms that are natural for all maps of globes.
For $A\in\Gaunt_n$, the bijections
\begin{equation}\label{eq:opmol-bsp21-autoequivalences-cells}
  \Hom(c_k,A)\longrightarrow\Hom(c_k,E(A)),\qquad x\longmapsto E(x)u_k,
\end{equation}
are natural in $A$ and commute with sources, targets, and units.
We show that they commute with compositions.

Let $0\leq i<k\leq n$, let $P=c_k\amalg_{c_i}c_k$ with summands $\mathrm{in}_1$ and $\mathrm{in}_2$, and write $\nabla=\nabla_{i,k}$ and $r^\pm=r^\pm_{i,k}$ (\lk{notation.1.1.10}{Notation\nobreakspace 1.1.10\null }).
The pair $(r^+,r^-)\colon P\to c_k\times c_k$ is injective on cells.
For $i=0$, it sends the objects $0,1,2$ to $(0,0),(1,0),(1,1)$.
On $\Hom_P(0,1)=c_{k-1}$ and $\Hom_P(1,2)=c_{k-1}$, one of the two components is the identity, and on $\Hom_P(0,2)=c_{k-1}\times c_{k-1}$, the components are the two projections.
The case $i>0$ is the $i$-fold suspension of this case.

Since $E$ preserves pushouts, there is an isomorphism $u_P\colon P\to E(P)$ with $u_P\,\mathrm{in}_a=E(\mathrm{in}_a)u_k$ for $a=1,2$.
By naturality on globes, $E(r^\pm)u_P=u_kr^\pm$.
Since $r^\pm\nabla=\id_{c_k}$ (\lk{section*.66}{Proposition\nobreakspace 1.1.28\null \nobreakspace\textup{{\textup  {(iii)}}\null }\nobreakspace\textup{{\textup  {(d)}}\null }}),
\[
  E(r^\pm)\,E(\nabla)u_k=u_k=u_kr^\pm\nabla=E(r^\pm)\,u_P\nabla.
\]
The pair $(E(r^+),E(r^-))$ is injective on cells because $(r^+,r^-)$ is, so $E(\nabla)u_k=u_P\nabla$.
Let $p\colon P\to A$ classify a composable pair of cells.
Then $E(p)u_P$ classifies the pair of their images, whose composite is
\[
  E(p)u_P\nabla=E(p)E(\nabla)u_k=E(p\nabla)u_k.
\]
Thus the bijections~\lk{equation.A.8}{Equation\nobreakspace A.8\null } form a natural isomorphism $\id\cong E$, so $F\cong R_U$.

\emph{Step~5: there is no transformation $R_V\to R_U$ for $U\neq V$, and the only transformation $R_U\to R_U$ is the identity.}
Composing with $R_V$, we may assume that $V=\varnothing$.
Let $\alpha\colon\id\to R_U$ be a transformation, and identify $R_U(c_k)$ with $c_k$ by the isomorphism that preserves its nonidentity $k$-cell.
Under this identification, $R_U$ exchanges the two faces $c_{k-1}\to c_k$ if and only if $k\in U$.
The component $\alpha_{c_0}$ is the identity.
Suppose that $\alpha_{c_{k-1}}$ is the identity.
By naturality, $\alpha_{c_k}$ carries the nonidentity $k$-cell of $c_k$ to a $k$-cell with the same source and target if $k\notin U$, and with exchanged source and target if $k\in U$.
The nonidentity $k$-cell is the only $k$-cell of $c_k$ with distinct source and target.
Hence $k\notin U$ and $\alpha_{c_k}=\id$.
By induction, $U=\varnothing$ and $\alpha$ is the identity on every globe.
Every cell of a strict $n$-category is a functor out of a globe, so $\alpha=\id$ by naturality.

By Steps~4 and~5, $U\mapsto R_U$ is an equivalence from the discrete group $(\Z/2)^n$ to $\Aut(\Gaunt_n^\omega)$.
By Steps~2 and~3, restriction along $f$ is fully faithful and essentially surjective.
\end{proof}

\begin{proposition}[Weak generation and correspondence base change in Barwick--Schommer-Pries]
\label{src:opmol-bsp21-axioms}
For every $n\geq0$, $\Catn{n}$ is a theory of $(\infty,n)$-categories in the sense of \cite[{\S7}]{BSP21} (\lk{convention.1.1.7}{Convention\nobreakspace 1.1.7\null }, \lk{theorem.A.3.6}{Theorem\nobreakspace A.3.6\null }).
It therefore satisfies the following two axioms:
\begin{enumerate}[label=\textup{(\roman*)}]
  \item\ilb{item:opmol-bsp21-axioms-weak-generation} \emph{Weak generation} \cite[{\S7, Axiom~C.2}]{BSP21}: if $\cE\subseteq\Catn{n}$ is a full subcategory containing the globes $c_0,\ldots,c_n$ and closed under small colimits, then $\cE=\Catn{n}$.
  \item\ilb{item:opmol-bsp21-axioms-correspondence-base-change} \emph{Internal homs for correspondences} \cite[{\S7, Axiom~C.3}]{BSP21}: for every $0\leq i\leq n$ and every functor $\eta\colon X\to c_i$ in $\Catn{n}$, base change
  \[
    \eta^*\colon(\Catn{n})_{/c_i}\longrightarrow(\Catn{n})_{/X}
  \]
  preserves small colimits.
\end{enumerate}
\end{proposition}

\begin{lemma}[{Suitable sites and Day reflection for flagged categories, cf.\ \cite[{Theorem~2.8}]{Cam23b} and \cite[{Theorem~3.4}]{Cam23b}}]
\label{lem:gbridge-campion-site-day-reflection}
Let $\cT\hookrightarrow\StrCat_\omega$ be a suitable site \cite[{Definition~2.1}]{Cam23b}: a small full subcategory whose objects are free strict $\omega$-categories $\Free(P)$ on finite torsion-free complexes $P$ \cite[{Definition~1.3}]{Cam23c}, closed under subcomplexes and containing $\Theta$, and hence containing the empty complex $\varnothing$.
Assume that every object of $\cT$ is isomorphic to the Steiner nerve of an augmented directed complex with a finite loop-free unital basis (\lk{proposition.A.8.2}{Proposition\nobreakspace A.8.2\null }).
Let $\iota\colon\Theta\hookrightarrow\cT$ be the inclusion, let $\Cat_\omega^{\mathrm{inc}}\hookrightarrow\PSh(\Theta)$ be the localization of $\PSh(\Theta)$ at the spine inclusions \cite[{Definition~1.10}]{Cam23b}, and let $N\colon\StrCat_\omega\to\Cat_\omega^{\mathrm{inc}}$ be the discrete $\Theta$-nerve $N(C)(\theta)=\Hom_{\StrCat_\omega}(\theta,C)$ \cite[{Definition~1.12}]{Cam23b}.
Let $J_{\cT}$ be the set of morphisms in $\PSh(\cT)$ consisting of the following two classes:
\begin{enumerate}[label=\textup{(\arabic*)}]
  \item\ilb{item:gbridge-campion-site-empty}
    the morphism $\varnothing_{\PSh(\cT)}\to\yo_{\cT}(\varnothing)$ from the initial presheaf to the representable of the empty complex;
  \item\ilb{item:gbridge-campion-site-attach}
    for every $m\geq0$, every $A\in\cT$, and every monomorphism $\partial c_m\rightarrowtail A$ in $\StrCat_\omega$ such that the strict pushout $A\amalg_{\partial c_m}c_m$ lies in $\cT$, the comparison morphism
    \[
      \yo_{\cT}(A)\mathop{\amalg}_{\yo_{\cT}(\partial c_m)}\yo_{\cT}(c_m)
      \longrightarrow
      \yo_{\cT}\bigl(A\mathop{\amalg}_{\partial c_m}c_m\bigr).
    \]
\end{enumerate}
Write $L_{\cT}\PSh(\cT)\hookrightarrow\PSh(\cT)$ for the accessible reflective localization at $J_{\cT}$ and $L_{\cT}$ for its reflector \cite[{Theorem~9.5.7.1, \href{https://kerodon.net/tag/06VH}{Tag\nobreakspace 06VH}}]{Lur18}.
\begin{enumerate}[label=\textup{(\roman*)}]
  \item\ilb{item:gbridge-campion-site-localization}
    Right Kan extension $\iota_*\colon\PSh(\Theta)\to\PSh(\cT)$ restricts to an equivalence $\iota_*\colon\Cat_\omega^{\mathrm{inc}}\xrightarrow{\simeq}L_{\cT}\PSh(\cT)$ with inverse $\iota^*$, under which $L_{\cT}\yo_{\cT}(A)\simeq\yo_{\cT}(A)$ corresponds to $N(A)$ for every $A\in\cT$.
  \item\ilb{item:gbridge-campion-site-day}
    Assume further that $\cT$ is monoidally suitable \cite[{Definition~3.1}]{Cam23b}, meaning that $\cT$ is closed under the strict Gray tensor product $\otimes^{\mathrm{str}}$ of $\StrCat_\omega$ \cite[{Theorem~2.10}]{AL20}.
    Then $L_{\cT}$ is compatible with associative Day convolution $\hat\otimes$ on $\PSh(\cT)$ (\lk{proposition.A.7.4}{Proposition\nobreakspace A.7.4\null }), so $\Cat_\omega^{\mathrm{inc}}\simeq L_{\cT}\PSh(\cT)$ is an exponential ideal carrying a monoidal biclosed structure $\otimes^{\mathrm{Cam}}$ with unit $c_0$ that preserves small colimits separately in each variable, for which both $L_{\cT}\colon(\PSh(\cT),\hat\otimes)\to(\Cat_\omega^{\mathrm{inc}},\otimes^{\mathrm{Cam}})$ and the fully faithful nerve $N|_{\cT}\colon(\cT,\otimes^{\mathrm{str}},c_0)\hookrightarrow(\Cat_\omega^{\mathrm{inc}},\otimes^{\mathrm{Cam}},c_0)$ are strong monoidal.
    Moreover, for every cocomplete monoidal $\infty$-category $\cE$ whose tensor product preserves small colimits separately in each variable, precomposition with $N|_{\cT}$ induces a fully faithful functor
    \[
      \Fun_{E_1}^{\mathrm{strong},\mathrm{cocts}}\bigl((\Cat_\omega^{\mathrm{inc}},\otimes^{\mathrm{Cam}}),\cE\bigr)
      \hookrightarrow
      \Fun_{E_1}^{\mathrm{strong}}\bigl((\cT,\otimes^{\mathrm{str}}),\cE\bigr),
    \]
    whose essential image consists of those strong monoidal functors $\cT\to\cE$ that send $\varnothing$ to an initial object and every pushout square of~\lk{section*.3086}{\textup{{\textup  {(2)}}\null }} to a pushout in $\cE$.
\end{enumerate}
\end{lemma}
\begin{proof}[prf:gbridge-campion-site-day-reflection]
Note that $\partial c_0=\varnothing$ and every $\partial c_m$ ($m\geq1$) is a subcomplex of $c_m\in\Theta$, so $\partial c_m\in\cT$ for every $m\geq0$.
Restriction $\iota^*\colon\PSh(\cT)\to\PSh(\Theta)$ preserves all small colimits, hence admits a right adjoint $\iota_*$ \cite[{Theorem~9.5.2.1, \href{https://kerodon.net/tag/06Q5}{Tag\nobreakspace 06Q5}}]{Lur18}.
For every $A\in\cT$ and $\theta\in\Theta$, $(\iota^*\yo_{\cT}(A))(\theta)=\Hom_{\StrCat_\omega}(\theta,A)=N(A)(\theta)$, so $\iota^*\yo_{\cT}(A)=N(A)$.
For every $\theta\in\Theta$, full faithfulness of $\iota$ gives $\iota^*\yo_{\cT}(\theta)=\yo_\Theta(\theta)$, yielding for every $X\in\PSh(\Theta)$ the natural equivalences
\[
  (\iota^*\iota_*X)(\theta)
  \;\simeq\;\Map_{\PSh(\cT)}\bigl(\yo_{\cT}(\theta),\iota_*X\bigr)
  \;\simeq\;\Map_{\PSh(\Theta)}\bigl(\yo_\Theta(\theta),X\bigr)
  \;\simeq\;X(\theta).
\]
Thus the counit $\iota^*\iota_*\to\id_{\PSh(\Theta)}$ is an equivalence and $\iota_*$ is fully faithful.

\emph{Assertion~\lk{section*.3087}{\textup{{\textup  {(i)}}\null }}.}
\emph{Step~1: $\iota_*$ sends $\Cat_\omega^{\mathrm{inc}}$ into $L_{\cT}\PSh(\cT)$.}
Let $X\in\Cat_\omega^{\mathrm{inc}}$.
For every morphism $u$ in $\PSh(\cT)$, $\Map_{\PSh(\cT)}(u,\iota_*X)\simeq\Map_{\PSh(\Theta)}(\iota^*u,X)$, so it suffices to check that $\iota^*u$ becomes an equivalence in $\Cat_\omega^{\mathrm{inc}}$ for every $u\in J_{\cT}$.
For $u\colon\varnothing_{\PSh(\cT)}\to\yo_{\cT}(\varnothing)$, every $\theta\in\Theta$ has at least one $0$-cell, so $\iota^*\yo_{\cT}(\varnothing)=N(\varnothing)=\varnothing_{\PSh(\Theta)}$ and $\iota^*u$ is already an equivalence in $\PSh(\Theta)$.
Now let $u$ be as in~\lk{section*.3086}{\textup{{\textup  {(2)}}\null }} for a monomorphism $\partial c_m\rightarrowtail A$ with $A,B:=A\amalg_{\partial c_m}c_m\in\cT$.
Since $\iota^*$ preserves pushouts, $\iota^*u$ is the comparison $N(A)\amalg_{N(\partial c_m)}N(c_m)\to N(B)$.
This becomes an equivalence in $\Cat_\omega^{\mathrm{inc}}$ by \lk{corollary.6.4.6}{Corollary\nobreakspace 6.4.6\null }.

\emph{Step~2: single-atom pushouts and subcomplex unions for $J_{\cT}$-local presheaves.}
Let $P$ be a finite torsion-free complex with $\Free(P)\in\cT$.
First suppose $K\subseteq P$ is a subcomplex and $a\in P_d\setminus K_d$ is a $d$-atom whose boundary atoms lie in $K$.
Then $L:=K\cup\{a\}$ is a subcomplex of $P$, so $\Free(K),\Free(L)\in\cT$.
For every $k<d$, $L_{\leq k}=K_{\leq k}$.
At $k=d$, $L_d=K_d\amalg\{a\}$, so $\Free(L_{\leq d})\cong\Free(K_{\leq d})\amalg_{\partial c_d}c_d$ \cite[{Theorem~1.4}]{Cam23c}.
For every $k>d$, $L_k=K_k$ with the same attaching maps $\partial c_k\to\Free(K_{\leq k-1})\to\Free(L_{\leq k-1})$, so commuting pushouts along~\cite[{Theorem~1.4}]{Cam23c} inductively yields $\Free(L_{\leq k})\cong\Free(K_{\leq k})\amalg_{\partial c_d}c_d$, and at $k=\dim P$ gives $\Free(L)\cong\Free(K)\amalg_{\partial c_d}c_d$.
Because the cell $\langle a\rangle\colon c_d\to\Free(L)$ has $d$-atom set $\{a\}\neq\varnothing$ \cite[{Definition~1.3}]{Cam23c}, it is nondegenerate, hence monic \cite[{Proposition~1.10}]{Cam23c}; its restriction $\partial c_d\to\Free(K)$ is therefore monic.

Now let $F\in L_{\cT}\PSh(\cT)$, and let $Q,R\subseteq P$ be subcomplexes with $Q\cup R=P$.
Order the finitely many atoms of $R\setminus Q$ as $a_1,\ldots,a_t$ in nondecreasing order of dimension $d_1\leq\cdots\leq d_t$.
Put $R_0:=Q\cap R$, $R_j:=R_{j-1}\cup\{a_j\}$, $Q_0:=Q$, and $Q_j:=Q_{j-1}\cup\{a_j\}$ for $1\leq j\leq t$.
Every boundary atom of $a_j$ lies in $R$ and has dimension less than $d_j$, hence belongs to $R_{j-1}$, so $R_j$ is a subcomplex of $R$ and $Q_j=Q\cup R_j$ is a subcomplex of $P$; thus $\Free(R_j),\Free(Q_j)\in\cT$.
For every $1\leq j\leq t$, the previous paragraph gives strict pushouts $\Free(R_j)\cong\Free(R_{j-1})\amalg_{\partial c_{d_j}}c_{d_j}$ and $\Free(Q_j)\cong\Free(Q_{j-1})\amalg_{\partial c_{d_j}}c_{d_j}$ along the same monic attaching map $\partial c_{d_j}\rightarrowtail\Free(R_{j-1})\to\Free(Q_{j-1})$.
Since $F$ is $J_{\cT}$-local, applying $F$ sends both the left-hand square and the outer rectangle of the diagram
\[
  \dg{212}{187.82211pt}{27.29158pt}{27.29158pt}
\]
to pullbacks in $\Spa$.
By pullback cancellation \cite[{Proposition~7.6.2.40, \href{https://kerodon.net/tag/03FZ}{Tag\nobreakspace 03FZ}}]{Lur18}, the right-hand square maps to a pullback in $\Spa$ for every $1\leq j\leq t$.
Pasting these squares from $j=1$ to $t$ gives an equivalence $F(\Free(P))\xrightarrow{\simeq}F(\Free(Q))\times_{F(\Free(Q\cap R))}F(\Free(R))$.

\emph{Step~3: every $F\in L_{\cT}\PSh(\cT)$ lies in the essential image of $\iota_*|_{\Cat_\omega^{\mathrm{inc}}}$.}
Let $F\in L_{\cT}\PSh(\cT)$.
For all $k\geq0$ and $\theta,\zeta\in\Theta$, the torsion-free complex $\Sigma^k(\theta\vee\zeta)$ \cite[{Example~1.7}]{Cam23c} is the union of its subcomplexes $\Sigma^k\theta$ and $\Sigma^k\zeta$ along their intersection $\Sigma^kc_0=c_k$.
Indeed, at $k=0$ the wedge glues $\theta$ and $\zeta$ at the single $0$-atom $c_0$, and each suspension adjoins two shared $0$-atoms while shifting all atom dimensions by one, proving the claim by induction on $k$.
By Step~2, $F(\Sigma^k(\theta\vee\zeta))\xrightarrow{\simeq}F(\Sigma^k\theta)\times_{F(c_k)}F(\Sigma^k\zeta)$.
Since $\tilde\Sigma$ preserves pushouts as a left adjoint into $\PSh(\Theta)_{\partial c_1//c_1}$ \cite[{Definition~1.6}]{Cam23b} and sends $\yo_\Theta(c_0)$ to $\yo_\Theta(c_1)$, the restriction $\iota^*F$ is local for every basic wedge inclusion \cite[{Definition~1.7}]{Cam23b}, so $\iota^*F\in\Cat_\omega^{\mathrm{inc}}$ \cite[{Lemma~1.9}]{Cam23b}.

Consider the unit $\eta_F\colon F\to\iota_*\iota^*F$ in $\PSh(\cT)$.
By Step~1, both $F$ and $\iota_*\iota^*F$ lie in $L_{\cT}\PSh(\cT)$.
Since the counit $\iota^*\iota_*\to\id$ is an equivalence, the triangle identity shows that $(\eta_F)_\theta$ is an equivalence for every $\theta\in\Theta$, in particular for every globe $c_m$ ($m\geq0$).
We show that $(\eta_F)_{\Free(P)}$ is an equivalence for every $\Free(P)\in\cT$ by lexicographic induction on $(\dim P,\# P_{\dim P})$, taking $\dim\varnothing=-1$.
When $\dim P=-1$, $P=\varnothing$ and both $F(\varnothing)$ and $(\iota_*\iota^*F)(\varnothing)$ are contractible because both presheaves are local for~\lk{section*.3085}{\textup{{\textup  {(1)}}\null }}.
When $\dim P=m\geq0$ and $\# P_m\geq1$, pick $a\in P_m$ and put $P':=P\setminus\{a\}$.
Since $a$ has maximal dimension in $P$, $P'$ is a subcomplex of $P$, so $\Free(P')\in\cT$, and Step~2 gives a strict pushout $\Free(P)\cong\Free(P')\amalg_{\partial c_m}c_m$ with monic attaching map $\partial c_m\rightarrowtail\Free(P')$.
Both $F$ and $\iota_*\iota^*F$ send this pushout to a pullback in $\Spa$.
Moreover, $\eta_F$ is an equivalence at $\Free(P')$ by induction, at $\partial c_m$ since $\dim(\partial c_m)=m-1<m$, and at $c_m\in\Theta$.
Hence $(\eta_F)_{\Free(P)}$ is an equivalence, completing the induction.
Thus $\eta_F$ is an equivalence, so $\iota_*\colon\Cat_\omega^{\mathrm{inc}}\to L_{\cT}\PSh(\cT)$ is an equivalence with inverse $\iota^*$.
Finally, for every $A\in\cT$, $\yo_{\cT}(A)(\varnothing)=\Hom_{\StrCat_\omega}(\varnothing,A)=\ast$ and $\yo_{\cT}(A)$ carries strict pushouts to pullbacks in $\Spa$, so $\yo_{\cT}(A)$ is already $J_{\cT}$-local; thus $L_{\cT}\yo_{\cT}(A)\simeq\yo_{\cT}(A)$, whose image under $\iota^*$ is $\iota^*\yo_{\cT}(A)=N(A)$.

\emph{Assertion~\lk{section*.3088}{\textup{{\textup  {(ii)}}\null }}.}
Since $c_0\in\Theta\hookrightarrow\cT$ is the unit of $\otimes^{\mathrm{str}}$ \cite[{Paragraph~2.11}]{AL20}, $\cT$ is a small monoidal category under $\otimes^{\mathrm{str}}$.
By \lk{proposition.A.7.4}{Proposition\nobreakspace A.7.4\null }, $\PSh(\cT)$ carries associative Day convolution $\hat\otimes$ preserving small colimits separately in each variable, with $\yo_{\cT}$ strong monoidal; since $\PSh(\cT)$ is presentable, $\hat\otimes$ is biclosed \cite[{Theorem~9.5.2.1, \href{https://kerodon.net/tag/06Q5}{Tag\nobreakspace 06Q5}}]{Lur18}.

\emph{Step~4: subcomplex identification for finite cellular factorizations.}
Suppose $X_0=\Free(P_0)$ and $X_r=\Free(P)$ are free on finite torsion-free complexes $P_0,P$, and $X_0\to X_1\to\cdots\to X_r$ is a chain of strict pushouts $X_j=X_{j-1}\amalg_{\partial c_{d_j}}c_{d_j}$ ($1\leq j\leq r$).
We claim that there exist subcomplexes $Q_0\subseteq Q_1\subseteq\cdots\subseteq Q_r=P$ with isomorphisms $X_j\xrightarrow{\cong}\Free(Q_j)$ compatible with the maps to $X_r=\Free(P)$, such that each $Q_j$ is obtained from $Q_{j-1}$ by adjoining a single $d_j$-atom $a_j\in P_{d_j}$.
Apply the colimit-preserving left adjoint $\lambda\colon\StrCat_\omega\to\mathsf{ADC}$ (\lk{notation.4.3.23}{Notation\nobreakspace 4.3.23\null }).
For every $Y\in\mathsf{ADC}$ and every $d\geq0$, the universal property of the pushout $Y\amalg_{\lambda(\partial c_d)}\lambda(c_d)$ in $\mathsf{ADC}$ adjoins a single free positive generator in degree $d$ and leaves all other degrees unchanged.
By \cite[{Theorem~1.4}]{Cam23c}, for every finite torsion-free complex $W$ we therefore have $\lambda(\Free(W))^*_k\cong\N[W_k]$ for every $k\geq0$, sending an atomic cell $\langle x\rangle$ to $x\in W_k$, identities to $0$, and composites to sums.
Applying this to $X_0=\Free(P_0)$ and the $r$ pushouts gives, for every $k\geq0$, an isomorphism of free commutative monoids
\[
  \N\bigl[(P_0)_k\amalg\{e_i\mid 1\leq i\leq r,\ d_i=k\}\bigr]
  \;\cong\;
  \lambda(X_r)^*_k
  \;\cong\;
  \N[P_k],
\]
where $e_i$ denotes the generating $d_i$-cell attached in step $i$.
Comparing the irreducible nonzero elements of these free commutative monoids yields a canonical bijection $\phi$ from $P_0\amalg\{e_1,\ldots,e_r\}$ to $P$ preserving dimensions.
Let $g$ be a generator in degree $n$ of $P_0\amalg\{e_1,\ldots,e_r\}$ with $x:=\phi(g)\in P_n$, so that as an $n$-cell of $\Free(P)$, $g$ has $n$-atom set $g_n=\{x\}$.
Because $X_r$ is freely generated as a strict $\omega$-category by $P_0\amalg\{e_1,\ldots,e_r\}$ and also by $P$, every $n$-cell whose degree-$n$ abelianization is a single generator is obtained from that generator by finitely many compositions $\circ_i$ ($0\leq i<n$) with cells having empty $n$-atom set.
For every $n$-cell $w$ of $\Free(P)$ with $w_n=\varnothing$, downward induction in~\cite[{Definition~1.3}]{Cam23c} shows that if $n\geq1$ and $m<n$ is maximal with $w_m\neq\varnothing$, then $w_{-m}=w_m\neq\varnothing$ and $w_{\pm s}=\varnothing$ for $m<s\leq n$.
Thus a composition $w\circ_i c$ or $c\circ_i w$ is nontrivial only when $0\leq i<m\leq n-1$, which is impossible for $n\leq1$; for $n\geq2$, the disjoint-union composition formula of~\cite[{Definition~1.3}]{Cam23c} implies that every nontrivial such composition leaves $\# c_s+\# c_{-s}$ unchanged for $m<s<n$ and strictly increases $\# c_m+\# c_{-m}$.
Hence no nontrivial whiskering exists for $n\leq1$, and for $n\geq2$ every nontrivial whiskering strictly increases the reverse-lexicographic tuple $(\# c_{n-1}+\# c_{-(n-1)},\ldots,\# c_1+\# c_{-1})$.
Comparing $\langle x\rangle$ built from $g$ and $g$ built from $\langle x\rangle$ forces $g=\langle x\rangle$ in $\Free(P)$.
For $0\leq j\leq r$, let $Q_j:=\phi(P_0\amalg\{e_1,\ldots,e_j\})\subseteq P$.
For every $a\in(Q_j)_k$ ($k\geq1$), the $(k-1)$-boundaries $\partial^\pm_{k-1}\langle a\rangle$ lie in the image of $X_j\to\Free(P)$, hence are composites of $\{\langle b\rangle\mid b\in(Q_j)_{k-1}\}$ and lower identities; since $a^+\cap a^-=\varnothing$ by acyclicity (\cite[{Definition~1.2}]{Cam23c}), the $(k-1)$-atom sets of $\partial^-_{k-1}\langle a\rangle$ and $\partial^+_{k-1}\langle a\rangle$ are $a^-$ and $a^+$ (\cite[{Definition~1.3}]{Cam23c}), so all $(k-1)$-atoms in $a^-$ and $a^+$ belong to $(Q_j)_{k-1}$ and $Q_j$ is a subcomplex of $P$.
Inducting on skeleta via~\cite[{Theorem~1.4}]{Cam23c} shows $X_0\xrightarrow{\cong}\Free(Q_0)$, and Step~2 inductively identifies $X_j\xrightarrow{\cong}\Free(Q_j)$ for $j=1,\ldots,r$, proving the claim.

\emph{Step~5: compatibility of $L_{\cT}$ with $\hat\otimes$.}
Since $\hat\otimes$ preserves small colimits in each variable and $L_{\cT}$-equivalences form the strongly saturated class generated by $J_{\cT}$ (\cite[{Proposition~9.6.9.23, \href{https://kerodon.net/tag/06XQ}{Tag\nobreakspace 06XQ}}]{Lur18}, \cite[{Corollary~9.6.9.25, \href{https://kerodon.net/tag/06XS}{Tag\nobreakspace 06XS}}]{Lur18}), it suffices to check that $L_{\cT}(f\hat\otimes\id_{\yo_{\cT}(z)})$ and $L_{\cT}(\id_{\yo_{\cT}(z)}\hat\otimes f)$ are equivalences for every $f\in J_{\cT}$ and every $z\in\cT$.
If $f$ is~\lk{section*.3085}{\textup{{\textup  {(1)}}\null }}, then $\hat\otimes$ preserves initial objects and biclosedness of $\otimes^{\mathrm{str}}$ \cite[{Theorem~2.10}]{AL20} gives $\varnothing\otimes^{\mathrm{str}}z=z\otimes^{\mathrm{str}}\varnothing=\varnothing$, so both $f\hat\otimes\id_{\yo_{\cT}(z)}$ and $\id_{\yo_{\cT}(z)}\hat\otimes f$ are again $\varnothing_{\PSh(\cT)}\to\yo_{\cT}(\varnothing)\in J_{\cT}$.

Now let $f$ be~\lk{section*.3086}{\textup{{\textup  {(2)}}\null }} for a monomorphism $\partial c_m\rightarrowtail A$ with $A,B:=A\amalg_{\partial c_m}c_m\in\cT$, and write $i_m\colon\partial c_m\rightarrowtail c_m$.
Write $z=\Free(Z)$ for a finite torsion-free complex $Z$, order the atoms of $Z$ as $y_1,\ldots,y_r$ in nondecreasing order of dimension $q_1\leq\cdots\leq q_r$, and set $z_0:=\varnothing$ and $z_j:=\Free(\{y_1,\ldots,y_j\})\in\cT$ ($1\leq j\leq r$).
By Step~2, $z_j\cong z_{j-1}\amalg_{\partial c_{q_j}}c_{q_j}$ for every $1\leq j\leq r$.
We verify that for all $m,q\geq0$, both pushout-products $i_m\mathbin{\square}i_q$ and $i_q\mathbin{\square}i_m$ in $\StrCat_\omega$ are pushouts of $\partial c_{m+q}\rightarrowtail c_{m+q}$.
If $m=0$ or $q=0$, then $i_0=(\varnothing\rightarrowtail c_0)$ and biclosedness with unit $c_0$ yields $i_0\mathbin{\square}i_q\cong i_q$ and $i_m\mathbin{\square}i_0\cong i_m$.
If $m,q\geq1$, then $\lambda(i_m)$ and $\lambda(i_q)$ are rigid monomorphisms of strong Steiner complexes whose bases differ by a single element of degree $m$ and $q$ respectively \cite[{Lemma~3.8}]{AL20}.
By \cite[{Proposition~3.5}]{AL20}, \cite[{Proposition~3.2}]{AL20}, and \cite[{Theorem~2.10}]{AL20}, $i_m\mathbin{\square}i_q$ identifies with $\nu(M_0)\rightarrowtail\nu(M_1)$ where $M_0$ is the strong Steiner subcomplex of $M_1=\lambda(c_m)\otimes\lambda(c_q)$ generated by all basis elements of degree less than $m+q$, missing only the single top basis element of degree $m+q$.
Since strong Steiner complexes are torsion-free complexes whose atoms are their basis elements (\lk{proposition.A.8.3}{Proposition\nobreakspace A.8.3\null }, \cite[{Remark~1.5}]{Cam23c}), $\nu(M_1)\cong\nu(M_0)\amalg_{\partial c_{m+q}}c_{m+q}$ \cite[{Theorem~1.4}]{Cam23c}.
Interchanging the roles of $m$ and $q$ in this calculation yields the same conclusion for $i_q\mathbin{\square}i_m$.

To treat $f\hat\otimes\id_{\yo_{\cT}(z)}$, set $d_j:=m+q_j$, and for $0\leq j\leq r$ define strict $\omega$-categories
\[
  K_j:=(\partial c_m\otimes^{\mathrm{str}}z)\mathop{\amalg}_{\partial c_m\otimes^{\mathrm{str}}z_j}(c_m\otimes^{\mathrm{str}}z_j),
  \qquad
  C_j:=(A\otimes^{\mathrm{str}}z)\mathop{\amalg}_{\partial c_m\otimes^{\mathrm{str}}z}K_j.
\]
Since $\otimes^{\mathrm{str}}$ preserves initial objects and pushouts separately in each variable \cite[{Theorem~2.10}]{AL20}, we have $K_0=\partial c_m\otimes^{\mathrm{str}}z$, $K_r=c_m\otimes^{\mathrm{str}}z$, $C_0=A\otimes^{\mathrm{str}}z$, and $C_r\cong B\otimes^{\mathrm{str}}z$.
Moreover, because $z_{j-1}\to z_j$ is a pushout of $i_{q_j}$, commuting pushouts exhibits $K_{j-1}\to K_j$ as a pushout of $i_m\mathbin{\square}i_{q_j}$, hence of $\partial c_{d_j}\rightarrowtail c_{d_j}$, and pushing out along $\partial c_m\otimes^{\mathrm{str}}z\to A\otimes^{\mathrm{str}}z$ exhibits $C_{j-1}\to C_j$ as a pushout of $\partial c_{d_j}\rightarrowtail c_{d_j}$ along the composite attaching map $\partial c_{d_j}\to K_{j-1}\to C_{j-1}$.
Since $\cT$ is closed under $\otimes^{\mathrm{str}}$, the endpoints $K_0,K_r,C_0,C_r$ lie in $\cT$.
Applying Step~4 to both chains $K_0\to\cdots\to K_r$ and $C_0\to\cdots\to C_r$ shows that every $K_j$ and $C_j$ is a subcomplex of $K_r$ or $C_r$, hence lies in $\cT$, and that every attaching map $\partial c_{d_j}\to K_{j-1}$ and $\partial c_{d_j}\to C_{j-1}$ is monic by Step~2.
Therefore both $\yo_{\cT}(K_{j-1})\amalg_{\yo_{\cT}(\partial c_{d_j})}\yo_{\cT}(c_{d_j})\to\yo_{\cT}(K_j)$ and $\yo_{\cT}(C_{j-1})\amalg_{\yo_{\cT}(\partial c_{d_j})}\yo_{\cT}(c_{d_j})\to\yo_{\cT}(C_j)$ belong to $J_{\cT}$ for every $1\leq j\leq r$.
In $L_{\cT}\PSh(\cT)$, applying pushout cancellation \cite[{Proposition~7.6.2.40, \href{https://kerodon.net/tag/03FZ}{Tag\nobreakspace 03FZ}}]{Lur18} to the diagram
\[
  \dg{213}{251.97229pt}{28.19157pt}{28.19157pt}
\]
shows that the right-hand square is a pushout for every $1\leq j\leq r$.
If $r=0$, then $z=\varnothing$ and $f\hat\otimes\id_{\yo_{\cT}(z)}$ is already an equivalence; for $r\geq1$, pasting these $r$ pushout squares from $j=1$ to $r$ shows that $L_{\cT}(f\hat\otimes\id_{\yo_{\cT}(z)})$ is an equivalence.
To treat $\id_{\yo_{\cT}(z)}\hat\otimes f$, define
\[
  K'_j:=(z\otimes^{\mathrm{str}}\partial c_m)\mathop{\amalg}_{z_j\otimes^{\mathrm{str}}\partial c_m}(z_j\otimes^{\mathrm{str}}c_m),
  \qquad
  C'_j:=(z\otimes^{\mathrm{str}}A)\mathop{\amalg}_{z\otimes^{\mathrm{str}}\partial c_m}K'_j
\]
for $0\leq j\leq r$.
Each step $K'_{j-1}\to K'_j$ and $C'_{j-1}\to C'_j$ is a pushout of $i_{q_j}\mathbin{\square}i_m$, hence of $\partial c_{d_j}\rightarrowtail c_{d_j}$, so Step~4, Step~2, and pushout cancellation in $L_{\cT}\PSh(\cT)$ yield that $L_{\cT}(\id_{\yo_{\cT}(z)}\hat\otimes f)$ is an equivalence.

\emph{Step~6: reflected monoidal structure and universal property.}
By Step~5 and \lk{proposition.A.7.5}{Proposition\nobreakspace A.7.5\null }, $L_{\cT}\PSh(\cT)\simeq\Cat_\omega^{\mathrm{inc}}$ inherits an associative monoidal structure $\otimes^{\mathrm{Cam}}$ with unit $c_0$ making $L_{\cT}$ strong monoidal.
Because $L_{\cT}$ preserves colimits and $\hat\otimes$ preserves small colimits separately in each variable, $\otimes^{\mathrm{Cam}}$ preserves small colimits separately in each variable and is biclosed \cite[{Theorem~9.5.2.1, \href{https://kerodon.net/tag/06Q5}{Tag\nobreakspace 06Q5}}]{Lur18}; by adjunction, both internal homs in $\PSh(\cT)$ into a $J_{\cT}$-local object are $J_{\cT}$-local, so $\Cat_\omega^{\mathrm{inc}}$ is an exponential ideal.
By~\lk{section*.3087}{\textup{{\textup  {(i)}}\null }}, $N|_{\cT}\simeq\iota^*\circ L_{\cT}\circ\yo_{\cT}$ is fully faithful and strong monoidal.
Let $\cE$ be a cocomplete monoidal $\infty$-category whose tensor product preserves small colimits separately in each variable.
Precomposition with $\yo_{\cT}$ identifies $\Fun_{E_1}^{\mathrm{strong},\mathrm{cocts}}(\PSh(\cT),\cE)$ with $\Fun_{E_1}^{\mathrm{strong}}(\cT,\cE)$ (\lk{proposition.A.7.4}{Proposition\nobreakspace A.7.4\null }), while precomposition with $L_{\cT}$ identifies $\Fun_{E_1}^{\mathrm{strong},\mathrm{cocts}}(\Cat_\omega^{\mathrm{inc}},\cE)$ with the full subcategory of $\Fun_{E_1}^{\mathrm{strong},\mathrm{cocts}}(\PSh(\cT),\cE)$ inverting the $L_{\cT}$-equivalences (\lk{proposition.A.7.7}{Proposition\nobreakspace A.7.7\null }, applied in a larger universe).
Here a functor $F\colon\Cat_\omega^{\mathrm{inc}}\to\cE$ preserves small colimits if and only if $F\circ L_{\cT}$ does, because $L_{\cT}$ is a reflective localization.
A colimit-preserving functor $\PSh(\cT)\to\cE$ inverts all $L_{\cT}$-equivalences if and only if it inverts $J_{\cT}$ (\cite[{Corollary~9.6.3.12, \href{https://kerodon.net/tag/06XT}{Tag\nobreakspace 06XT}}]{Lur18}).
By the definition of $J_{\cT}$, this holds if and only if its restriction to $\cT$ sends $\varnothing$ to an initial object and every pushout square of~\lk{section*.3086}{\textup{{\textup  {(2)}}\null }} to a pushout in $\cE$.
\end{proof}

\begin{proposition}[Campion's flagged categories, Gray cubes and Gray product {\cite[{Definition~1.10}]{Cam23b}}]
\label{src:gbridge-cam23b-setting}
\nn{}
\begin{enumerate}[label=\textup{(\roman*)}]
  \item\ilb{item:gbridge-cam23b-setting-flagged}
    Campion's $\infty$-category $\Cat_\omega^{\mathrm{inc}}$ of flagged $(\infty,\omega)$-categories is the localization of $\PSh(\Theta)$ at the spine inclusions \cite[{Definition~1.10}]{Cam23b}; it is the limit of the truncation tower $\Cat_{N+1}^{\mathrm{inc}}\to\Cat_N^{\mathrm{inc}}$ of restrictions along $\Theta_N\hookrightarrow\Theta_{N+1}$ (\cite[{Remark~1.11}]{Cam23b}, \cite[{Remark~2.9}]{Cam22}).
  \item\ilb{item:gbridge-cam23b-setting-cubes}
    The Gray cube category $\square$ is the full subcategory of the $1$-category $\StrCat_\omega$ of strict $\omega$-categories on the Gray powers $\square^n=[1]^{\otimes n}$, $n\geq0$, of the arrow; its morphisms are \emph{all} strict functors, and it is monoidal under the strict Gray product of Ara--Maltsiniotis and Steiner (\cite[{introduction, paragraph ``Context''}]{Cam23b}; \cite[{\S0.1}]{Cam22}).
  \item\ilb{item:gbridge-cam23b-setting-canonical}
    The canonical functor $\square\to\Cat_\omega^{\mathrm{inc}}$ is the restriction of the discrete nerve $\StrCat_\omega\to\PSh(\Theta)$, $C\mapsto\Hom_{\StrCat_\omega}(-,C)$, which lands in $\Cat_\omega^{\mathrm{inc}}$ \cite[{Definition~1.12}]{Cam23b}.
  \item\ilb{item:gbridge-cam23b-setting-product}
    Let $\cT$ be the monoidally suitable site of finite, unital, strongly loop-free Steiner complexes (\cite[{Example~3.2}]{Cam23b}, \lk{proposition.A.8.1}{Proposition\nobreakspace A.8.1\null }), which contains $\Theta$ \cite[{Definition~2.1}]{Cam23b} and the empty complex $\varnothing$.
    By \lk{section*.3088}{Lemma\nobreakspace A.3.22\null \nobreakspace\textup{{\textup  {(ii)}}\null }}, Day convolution of the strict Gray product on $\PSh(\cT)$ descends to a monoidal biclosed structure $\otimes^{\mathrm{Cam}}$ with unit $c_0$ on $\Cat_\omega^{\mathrm{inc}}$ that preserves small colimits separately in each variable and for which the fully faithful nerve $\cT\hookrightarrow\Cat_\omega^{\mathrm{inc}}$ is strong monoidal.
    Since Steiner's cubes have finite, unital, strongly loop-free bases (\lk{proposition.A.8.4}{Proposition\nobreakspace A.8.4\null }), $\square\hookrightarrow\cT$ is closed under $\otimes^{\mathrm{Cam}}$, and the induced monoidal structure on $\square$ is the strict Gray product.
\end{enumerate}
\end{proposition}

\section{Segal objects and quasi-units}\label{sec:anchor-quasi-units}

The extension of quasi-unital semi-Segal objects supplies units for arrays and for the active-necklace calculus.

\begin{theorem}[Quasi-unital category objects {\cite[{Theorem~4.14}]{Hau21}}]
\label{src:actnec-hau21-quasi-unital}
Let $\cC$ be an $\infty$-category with finite limits (in particular $\cC=\CatInf$), and let $\Cat_{\mathrm{nu}}(\cC)\hookrightarrow\Fun(\Delta_{\inj}^{\op},\cC)$ be the full subcategory of semisimplicial objects $X$ satisfying the Segal condition that for every $b\geq2$, the spine map $X_b\to X_1\times_{X_0}\cdots\times_{X_0}X_1$ is an equivalence.
\begin{enumerate}[label=\textup{(\roman*)}]
  \item\ilb{item:actnec-hau21-quasi-unital-embed}
  Restriction along $\Delta_{\inj}^{\op}\to\Delta^{\op}$ identifies the $\infty$-category $\Cat(\cC)$ of category objects in $\cC$ with the subcategory $\Cat_{\mathrm{qu}}(\cC)\hookrightarrow\Cat_{\mathrm{nu}}(\cC)$ of quasi-unital non-unital category objects and quasi-unital morphisms \cite[{Theorem~4.14}]{Hau21}.
  \item\ilb{item:actnec-hau21-quasi-unital-map}
  For all $X,Y\in\Cat(\cC)$, the induced map $\Map_{\Cat(\cC)}(X,Y)\to\Map_{\Cat_{\mathrm{nu}}(\cC)}(X,Y)$ is a monomorphism of spaces whose image consists of those morphisms $\psi\colon X\to Y$ in $\Cat_{\mathrm{nu}}(\cC)$ admitting a homotopy $h\colon\psi_1\circ s_0^X\simeq s_0^Y\circ\psi_0$ in $\Map_{\cC}(X_0,Y_1)$ whose image $(d_1,d_0)_*(h)$ in $\Map_{\cC}(X_0,Y_0\times Y_0)$ agrees with the composite equivalence \cite[{Definition~4.10}]{Hau21}
  \begin{equations*}[rL]
    (d_1,d_0)\circ\psi_1\circ s_0^X
    &\simeq(\psi_0\times\psi_0)\circ(d_1,d_0)\circ s_0^X
    \simeq(\psi_0\times\psi_0)\circ\diag_{X_0}\\
    &\simeq{\diag_{Y_0}}\circ\psi_0
    \simeq(d_1,d_0)\circ s_0^Y\circ\psi_0.
  \end{equations*}
\end{enumerate}
\end{theorem}

\begin{proposition}[{Quasi-unital Segal objects, \cite[{Theorem~4.14, Corollaries~4.15 and~4.17}]{Hau21}}]
\label{src:arrgen-quasi-unital-extension}
Let $\cC$ be an $\infty$-category with finite limits, with the notation of \lk{definition.14.2.5}{Definition\nobreakspace 14.2.5\null }.
\begin{enumerate}[label=\textup{(\roman*)}]
  \item\ilb{item:arrgen-quasi-unital-extension-category-objects}
    Restriction $j^*\colon\Cat(\cC)\to\Cat_{\mathrm{nu}}(\cC)$ induces an equivalence $\Cat(\cC)\xrightarrow{\simeq}\Cat_{\mathrm{qu}}(\cC)$, and $j^*$ sends $s_0\colon X_0\to X_1$ to a quasi-unit of $j^*X$ \cite[{Theorem~4.14}]{Hau21}.
  \item\ilb{item:arrgen-quasi-unital-extension-iterated}
    For every $n\geq1$, restriction along $(j^{\op})^n\colon(\Delta_{\inj}^{\op})^n\to(\Delta^{\op})^n$ induces an equivalence $\Cat^n(\cC)\xrightarrow{\simeq}\Cat_{\mathrm{qu}}^n(\cC)$ \cite[{Corollary~4.15}]{Hau21}.
  \item\ilb{item:arrgen-quasi-unital-extension-reduced-segal-objects}
    For every $n\geq1$, restriction along $(j^{\op})^n$ restricts to an equivalence $\Seg^n(\cC)\xrightarrow{\simeq}\Seg_{\mathrm{qu}}^n(\cC)$ \cite[{Corollary~4.17}]{Hau21}.
\end{enumerate}
\end{proposition}

\begin{proposition}[Uniqueness of quasi-units]
\label{src:arrgen-hau21-quasi-unit-uniqueness}
Let $\cC$ be an $\infty$-category with finite limits and let $X$ be a non-unital category object in $\cC$.
A quasi-unit for $X$ is a quasi-unit for the corresponding non-unital associative algebra in the monoidal slice $\cC_{/X_0,X_0}^{\otimes}$, whose unit is $\Delta_{X_0}$.
Any two quasi-units are equivalent in that slice \cite[{Remark~4.8}]{Hau21}.
\end{proposition}

\section{Segalification and necklaces}\label{sec:anchor-segalification}

The Segalification formula provides the necklace colimits used in the attachment calculus.
The reductions to molecular necklaces are proved in the body.

\begin{proposition}[{Categorification of right fibrations (\cite[{Corollaries~2.9--2.10}]{BS25})}]
\label{src:unival-bs25-right-fibrations}
Let $G_\infty^{\mathrm L}\colon\PSh(\Delta)\to\CatInf$ be left adjoint to the Segal nerve $G_\infty$ (\lk{theorem.A.3.7}{Theorem\nobreakspace A.3.7\null }).
For every simplicial space $X$, write $\mathrm{RFib}(X)$ for the full subcategory of $\PSh(\Delta)_{/X}$ on maps with cartesian last-vertex squares in every degree.
Then $G_\infty^{\mathrm L}$ induces an equivalence
\[
  \mathrm{RFib}(X)\xrightarrow{\simeq}\mathrm{RFib}(G_\infty^{\mathrm L}X).
\]
The inverse sends $q\colon\mathcal R\to G_\infty^{\mathrm L}X$ to $X\times_{G_\infty(G_\infty^{\mathrm L}X)}G_\infty(\mathcal R)\to X$ along the reflection unit
(\cite[{Corollary~2.9}]{BS25}).
\end{proposition}

\begin{proposition}[{Presentation contexts, \cite[{Definition~1.2, Lemma~1.4, Definition~1.5, and Remark~1.6}]{BS25}}]
\label{src:cpd-bs25-contexts}
Let $\mathbb L$ be a reflective localization of $\PSh(\cC)$ for which every representable presheaf is local, and let $\cN\hookrightarrow\PSh(\cC)$ be a full subcategory that contains the representables and for which $\mathbb L(N)$ is representable for every $N\in\cN$.
Write $i\colon\cC\hookrightarrow\cN$ for the Yoneda embedding and $\ell\colon\cN\to\cC$ for its left adjoint, with $\yo(\ell N)\simeq\mathbb L(N)$.
Then $Q=\ell_!i_*$ admits a natural $\mathbb L$-local equivalence $\id\to Q$ and is computed by the pointwise left Kan extension formula
\[
  (QX)(c)\simeq\colim_{(N,\,c\to\ell(N))\in(\cN\times_{\cC}\cC_{c/})^{\op}}\Map_{\PSh(\cC)}(N,X)
\]
\cite[{Lemma~1.4 and Remark~1.6}]{BS25}.
\end{proposition}

\begin{proposition}[{Endpoint fibres of Segalification, \cite[{Lemma~1.18}]{BS25}}]
\label{src:cpd-bs25-endpoint-fibres}
For every simplicial space $X\in\Fun(\Delta^{\op},\Spa)$ and all $x,y\in X_0$, the fibre of $(d_1,d_0)\colon(\Lseg X)_1\to X_0\times X_0$ over $(x,y)$ is naturally equivalent to
\[
  \colim_{T\in\Nec^{\op}}X(T)(x,y)\simeq\abs{\Nec_{/(X,x,y)}},
\]
where $X(T)(x,y)$ is the outer-vertex fibre of $X(T)\to X_0\times X_0$ \cite[{Lemma~1.18}]{BS25}.
\end{proposition}

\begin{proposition}[{Siftedness of $\Nec^{\op}$ and finite products, cf.\ \cite[{Lemmas~1.26 and~1.27}]{BS25}}]
\label{src:cpd-bs25-sifted}
The opposite category $\Nec^{\op}$ is sifted, and $\Lseg\colon\Fun(\Delta^{\op},\Spa)\to\Fun(\Delta^{\op},\Spa)$ preserves finite products.
\end{proposition}
\begin{proof}[prf:cpd-bs25-sifted]
Let $G_\infty^{\mathrm L}\colon\PSh(\Delta)\to\CatInf$ be left adjoint to the Segal nerve (\lk{theorem.A.3.7}{Theorem\nobreakspace A.3.7\null }).
Complete Segal spaces are Segal, so $G_\infty^{\mathrm L}$ inverts the units $X\to\Lseg X$.

\emph{Step~1: $G_\infty^{\mathrm L}$ preserves finite products.}
It carries $\Delta^0$ to the terminal category.
Since $\CatInf$ is cartesian closed, $(X,Y)\mapsto G_\infty^{\mathrm L}(X\times Y)$ and $(X,Y)\mapsto G_\infty^{\mathrm L}X\times G_\infty^{\mathrm L}Y$ preserve colimits in each variable.
On a pair $(\Delta^p,\Delta^q)$, the comparison map is the identity of $[p]\times[q]$.

\emph{Step~2: $\Lseg$ preserves finite products.}
The terminal simplicial space is Segal.
For simplicial spaces $X$ and $Y$, the comparison map $\Lseg(X\times Y)\to\Lseg X\times\Lseg Y$ is a map of Segal spaces, and $G_\infty^{\mathrm L}$ inverts it by Step~1.
By \lk{proposition.A.3.13}{Proposition\nobreakspace A.3.13\null }, it induces equivalences on endpoint fibres.
In degree~$0$, it is the identity of $X_0\times Y_0$ (\lk{proposition.2.2.4}{Proposition\nobreakspace 2.2.4\null }).
Hence it is an equivalence in degree~$1$, and by the Segal conditions in every degree.

\emph{Step~3: $\Nec^{\op}$ is sifted.}
The category $\Nec$ is nonempty.
Let $A,B\in\Nec$, and let $p$ and $q$ be the numbers of edges in the spines of $A$ and $B$.
Let $x$ and $y$ be the pairs of initial vertices and of terminal vertices in $A\times B$.
The slice of the diagonal $\Nec\to\Nec\times\Nec$ over $(A,B)$ is the category $\Nec_{/(A\times B,x,y)}$.
By \lk{proposition.A.5.3}{Proposition\nobreakspace A.5.3\null }, its classifying space is the fibre of $\Lseg(A\times B)_1$ over $(x,y)$.
By Step~2 and \cite[{Lemma~1.12}]{BS25},
\[
  \Lseg(A\times B)\simeq\Lseg A\times\Lseg B\simeq\Delta^p\times\Delta^q,
\]
so this fibre is the space of arrows $(0,0)\to(p,q)$ in $[p]\times[q]$, which is a point.
Hence the diagonal of $\Nec^{\op}$ is final.
\end{proof}

\begin{proposition}[{Ordered iterated Segalification, \cite[{Theorem~D, Lemma~2.15, Proposition~2.16, and Warning~2.17}]{BS25}}]
\label{src:cpd-bs25-iterated}
For every reduced $n$-fold simplicial space $X\colon(\Delta^{\op})^n\to\Spa$ (\lk{definition.1.1.13}{Definition\nobreakspace 1.1.13\null }), $\Lseg_n\cdots\Lseg_1X$ (\lk{notation.2.2.1}{Notation\nobreakspace 2.2.1\null }) is a reduced $n$-fold Segal space computing the Segal reflection of $X$ \cite[{Theorem~D, Lemma~2.15, Proposition~2.16, and Warning~2.17}]{BS25}.
\end{proposition}

\begin{proposition}[{The unit inclusion is equifibered, \cite[{Example~2.1.21}]{BS26}}]
\label{src:cpd-bs26-unit-inclusion-eqf}
For a commutative monoid $N\in\CMon(\Spa)$, the unit inclusion $N^\times\hookrightarrow N$ is equifibered.
\end{proposition}

\begin{proposition}[{Equifibered maps and the bar construction, \cite[{Observation~2.2.23}]{BS26}}]
\label{src:cpd-bs26-culf}
A morphism $f\colon M\to N$ in $\CMon(\Spa)$ is equifibered if and only if the induced bar map $B_\bullet f\colon B_\bullet M\to B_\bullet N$ is CULF, i.e.\ cartesian on every endpoint-preserving ordinal map.
\end{proposition}

\begin{proposition}[{Free commutative monoid maps are equifibered, \cite[{Example~2.1.6 and Observation~2.2.23}]{BS26}}]
\label{src:cpd-bs26-free-eqf}
For every morphism $u\colon E'\to E$ in $\Spa$, the induced morphism $\mathbb F(u)\colon\mathbb F(E')\to\mathbb F(E)$ of free commutative monoids (\lk{notation.2.3.4}{Notation\nobreakspace 2.3.4\null }) is equifibered: the naturality square for binary addition
\[
  \dg{214}{157.73657pt}{29.3679pt}{29.57356pt}
\]
is cartesian in $\Spa$, and equivalently the bar-construction morphism $G_{\mathbb F(u)}^{(1)}\colon G_{\mathbb F(E')}^{(1)}\to G_{\mathbb F(E)}^{(1)}$ (\lk{construction.2.3.6}{Construction\nobreakspace 2.3.6\null }) is cartesian on all endpoint-preserving maps in $\Delta$ \cite[{Example~2.1.6 and Observation~2.2.23}]{BS26}.
\end{proposition}

\begin{proposition}[{CULF maps of Segal spaces are detected on $d^1$, \cite[{Proposition~3.7, Lemma~4.1, and Lemma~4.3}]{GCKT18}}]
\label{src:cpd-gckt18-culf-segal}
Let $f\colon X\to Y$ be a morphism of Segal spaces in $\Fun(\Delta^{\op},\Spa)$ (\lk{definition.1.1.13}{Definition\nobreakspace 1.1.13\null }).
Then $f$ is cartesian on every endpoint-preserving map $\beta\colon[m]\to[p]$ in $\Delta$ if and only if the naturality square of $f$ on the inner coface $d^1\colon[1]\to[2]$ is cartesian \cite[{Proposition~3.7, Lemma~4.1, and Lemma~4.3}]{GCKT18}.
\end{proposition}

\section{Algebraic patterns and polynomial monads}\label{sec:anchor-patterns}

The nerve theorem adapts monadicity for Segal objects.
The occurrence calculation uses left Kan extension along a morphism of patterns.

\begin{proposition}[{Monadicity of restriction to elementary objects, \cite[{Corollary~8.2}]{CH21}}]
\label{src:nerve-ch21-monadicity}
For every algebraic pattern $\cO$ (\lk{notation.5.1.11}{Notation\nobreakspace 5.1.11\null }) and every presentable $\infty$-category $\cC$, right Kan extension $i_{\cO,*}$ induces an equivalence $\Fun(\cO^{\mathrm{el}},\cC)\xrightarrow{\simeq}\Seg_{\cO^{\mathrm{int}}}(\cC)$, and restriction $U_{\cO}\colon\Seg_{\cO}(\cC)\to\Fun(\cO^{\mathrm{el}},\cC)$ is monadic \cite[{Corollary~8.2}]{CH21}.
\end{proposition}

\begin{proposition}[{Pointwise formula for inert left Kan extension, \cite[{Lemma~7.2}]{CH21}}]
\label{src:nerve-ch21-lke}
For every algebraic pattern $\cO$ (\lk{notation.5.1.11}{Notation\nobreakspace 5.1.11\null }), since $j_{\cO}$ has unique lifting of inert morphisms, left Kan extension $j_{\cO,!}\colon\Fun(\cO^{\mathrm{int}},\Spa)\to\Fun(\cO,\Spa)$ evaluates at each $O\in\cO$ as
\[
  (j_{\cO,!}H)(O)\simeq\colim_{O'\in\Act_{\cO}(O)}H(O')
\]
\cite[{Lemma~7.2}]{CH21}.
\end{proposition}

\begin{proposition}[{Free Segal spaces over an extendable pattern, \cite[{Corollary~8.12}]{CH21}}]
\label{src:nerve-ch21-extendable-free}
For every extendable algebraic pattern $\cO$ (\lk{section*.440}{Definition\nobreakspace 5.1.12\null \nobreakspace\textup{{\textup  {(1)}}\null }}), the space category $\Spa$ is $\cO$-admissible \cite[{Example~8.10}]{CH21}, and the left adjoint $\Free_{\cO}$ of $U_{\cO}\colon\Seg_{\cO}(\Spa)\to\Fun(\cO^{\mathrm{el}},\Spa)$ is given by $\Free_{\cO}\simeq j_{\cO,!}i_{\cO,*}$ \cite[{Corollary~8.12}]{CH21}.
\end{proposition}

\begin{proposition}[{Polynomiality of the free Segal space monad, \cite[{Proposition~10.6}]{CH21}}]
\label{src:nerve-ch21-polynomial}
For every extendable algebraic pattern $\cO$ (\lk{section*.440}{Definition\nobreakspace 5.1.12\null \nobreakspace\textup{{\textup  {(1)}}\null }}), the free Segal space monad $T_{\cO}=U_{\cO}\Free_{\cO}$ on $\Fun(\cO^{\mathrm{el}},\Spa)$ is polynomial (\lk{definition.5.1.13}{Definition\nobreakspace 5.1.13\null }) \cite[{Proposition~10.6}]{CH21}.
\end{proposition}

\begin{proposition}[{Completeness of the free Segal space monad, \cite[{Proposition~15.4}]{CH21}}]
\label{src:nerve-ch21-monad-complete}
For every slim extendable algebraic pattern $\cO$ (\lk{definition.5.1.12}{Definition\nobreakspace 5.1.12\null }), the free Segal space monad $T_{\cO}$ is a complete polynomial monad (\lk{section*.442}{Definition\nobreakspace 5.1.14\null \nobreakspace\textup{{\textup  {(1)}}\null }}) \cite[{Proposition~15.4}]{CH21}.
\end{proposition}

\begin{proposition}[{Naturality of saturation, \cite[{Remark~14.13}]{CH21}}]
\label{src:nerve-ch21-saturation-natural}
Let $f\colon\cO\to\cP$ be a Segal morphism between slim extendable algebraic patterns (\lk{definition.5.1.12}{Definition\nobreakspace 5.1.12\null }, \lk{section*.786}{Definition\nobreakspace 7.4.6\null \nobreakspace\textup{{\textup  {(1)}}\null }}), and write $f_!\colon\Fun(\cO,\Spa)\to\Fun(\cP,\Spa)$ for left Kan extension along $f$.
For $\cQ\in\{\cO,\cP\}$, write $L_{\Seg}\colon\Fun(\cQ,\Spa)\to\Seg_{\cQ}(\Spa)$ for the left adjoint to the inclusion $\Seg_{\cQ}(\Spa)\hookrightarrow\Fun(\cQ,\Spa)$.
Then the composite $L_{\Seg}f_!$ restricts to a left adjoint $L_{\Seg}f_!\colon\Seg_{\cO}(\Spa)\to\Seg_{\cP}(\Spa)$ to $f^*\colon\Seg_{\cP}(\Spa)\to\Seg_{\cO}(\Spa)$, and the saturation morphisms $\sigma_{\cO}$ and $\sigma_{\cP}$ (\lk{section*.443}{Definition\nobreakspace 5.1.14\null \nobreakspace\textup{{\textup  {(2)}}\null }}) fit into a commutative square of morphisms of algebraic patterns
\[
  \dg{215}{77.41563pt}{29.84428pt}{26.57103pt}
\]
in which $\overline{f}^{\op}\colon\overline{\cO}^{\op}\to\overline{\cP}^{\op}$ is the restriction of $L_{\Seg}f_!$ to the full subcategories $\overline{\cO}^{\op}\hookrightarrow\Seg_{\cO}(\Spa)$ and $\overline{\cP}^{\op}\hookrightarrow\Seg_{\cP}(\Spa)$ (\cite[{Remark~14.13}]{CH21}).
If $f^*\colon\Seg_{\cP}(\Spa)\to\Seg_{\cO}(\Spa)$ and $f^{\mathrm{el}}\colon\cO^{\mathrm{el}}\to\cP^{\mathrm{el}}$ are equivalences, then $\overline{f}\colon\overline{\cO}\to\overline{\cP}$ is an equivalence of algebraic patterns.
\end{proposition}
\begin{proof}[prf:nerve-ch21-saturation-natural]
\emph{Step~1: $L_{\Seg}f_!$ restricts to $\overline{f}^{\op}\colon\overline{\cO}^{\op}\to\overline{\cP}^{\op}$.}
For $\cQ\in\{\cO,\cP\}$, write $\Lambda_{\cQ}=L_{\Seg}\circ\yo\colon\cQ^{\op}\to\Seg_{\cQ}(\Spa)$.
For $\cQ\in\{\cO,\cP\}$, \cite[{Corollary~14.8}]{CH21} implies that $\overline{\cQ}^{\op}\hookrightarrow\Seg_{\cQ}(\Spa)$ is the full subcategory on the essential image of $\Lambda_{\cQ}$, and that the induced essentially surjective functor $\sigma_{\cQ}\colon\cQ\to\overline{\cQ}$ preserves inert and active morphisms.
For $\cQ\in\{\cO,\cP\}$ and $E\in\cQ^{\mathrm{el}}$, \cite[{Lemma~14.3}]{CH21} and \lk{proposition.A.6.1}{Proposition\nobreakspace A.6.1\null } identify $\Lambda_{\cQ}(E)$ with the free $T_{\cQ}$-algebra on the representable at $E$.
Thus for $\cQ\in\{\cO,\cP\}$, $\overline{\cQ}^{\mathrm{el}}$ is the essential image of $\cQ^{\mathrm{el}}$ under $\sigma_{\cQ}$ (\lk{section*.442}{Definition\nobreakspace 5.1.14\null \nobreakspace\textup{{\textup  {(1)}}\null }}), so $\sigma_{\cQ}$ is a morphism of algebraic patterns.
By \cite[{Remark~14.13}]{CH21}, the left adjoint $L_{\Seg}f_!\colon\Seg_{\cO}(\Spa)\to\Seg_{\cP}(\Spa)$ to $f^*$ satisfies $(L_{\Seg}f_!)\circ\Lambda_{\cO}\simeq\Lambda_{\cP}\circ f^{\op}$.
Hence $L_{\Seg}f_!$ restricts on the essential images of $\Lambda_{\cO}$ and $\Lambda_{\cP}$ to a functor $\overline{f}^{\op}\colon\overline{\cO}^{\op}\to\overline{\cP}^{\op}$ such that $\overline{f}\circ\sigma_{\cO}\simeq\sigma_{\cP}\circ f$.

\emph{Step~2: $\overline{f}$ is a morphism of algebraic patterns.}
Since $f$ preserves elementary objects and $\overline{\cO}^{\mathrm{el}}$ and $\overline{\cP}^{\mathrm{el}}$ are the essential images of $\cO^{\mathrm{el}}$ and $\cP^{\mathrm{el}}$ under $\sigma_{\cO}$ and $\sigma_{\cP}$, the functor $\overline{f}$ preserves elementary objects.
By \cite[{Corollary~14.8(iii)}]{CH21}, a morphism in $\overline{\cO}$ is active if and only if it is equivalent in $\Fun(\Delta^1,\overline{\cO})$ to the image under $\sigma_{\cO}$ of an active morphism in $\cO$.
Because $f$ and $\sigma_{\cP}$ preserve active morphisms and $\overline{f}$ preserves equivalences, $\overline{f}$ preserves active morphisms.

For $\cQ\in\{\cO,\cP\}$, write $\cK(T_{\cQ})\hookrightarrow\Seg_{\cQ}(\Spa)$ for the Kleisli $\infty$-category of the polynomial monad $T_{\cQ}$, spanned by the free $T_{\cQ}$-algebras (\lk{proposition.A.6.1}{Proposition\nobreakspace A.6.1\null }, \lk{proposition.A.6.4}{Proposition\nobreakspace A.6.4\null }).
Since $f$ is a Segal morphism preserving elementary objects, $U_{\cO}\circ f^*\simeq(f^{\mathrm{el}})^*\circ U_{\cP}$.
Writing $f^{\mathrm{el}}_!\colon\Fun(\cO^{\mathrm{el}},\Spa)\to\Fun(\cP^{\mathrm{el}},\Spa)$ for left Kan extension along $f^{\mathrm{el}}$ and passing to left adjoints (\lk{proposition.A.6.1}{Proposition\nobreakspace A.6.1\null }) gives the equivalence
\[
  (L_{\Seg}f_!)\circ\Free_{\cO}\;\simeq\;\Free_{\cP}\circ f^{\mathrm{el}}_!.
\]
For every morphism $\psi$ in $\Fun(\cO^{\mathrm{el}},\Spa)$, we therefore have $(L_{\Seg}f_!)(\Free_{\cO}(\psi))\simeq\Free_{\cP}(f^{\mathrm{el}}_!(\psi))$ in $\Fun(\Delta^1,\cK(T_{\cP}))$.
Every inert morphism in $\overline{\cO}^{\op}\hookrightarrow\cK(T_{\cO})$ is inert in $\cK(T_{\cO})$, hence is equivalent in $\Fun(\Delta^1,\cK(T_{\cO}))$ to a free morphism in $\cK(T_{\cO})$ (\cite[{Theorem~12.1, Definition~12.12, and Corollary~12.21}]{CH21}).
Every free morphism in $\cK(T_{\cP})$ is inert (\cite[{Lemma~12.17}]{CH21}).
Hence $L_{\Seg}f_!$ sends inert morphisms of $\overline{\cO}^{\op}$ to inert morphisms in $\cK(T_{\cP})$ with endpoints in $\overline{\cP}^{\op}$, which are inert in $\overline{\cP}^{\op}$ (\cite[{Corollary~12.21}]{CH21}).
Thus $\overline{f}$ preserves inert morphisms.

\emph{Step~3: $\overline{f}$ is an equivalence of algebraic patterns when $f^*$ and $f^{\mathrm{el}}$ are equivalences.}
Suppose that $f^*$ and $f^{\mathrm{el}}$ are equivalences.
Then the left adjoints $L_{\Seg}f_!$ and $f^{\mathrm{el}}_!$ are equivalences:
\[
  L_{\Seg}f_!\colon\Seg_{\cO}(\Spa)\xrightarrow{\;\simeq\;}\Seg_{\cP}(\Spa),
  \qquad
  f^{\mathrm{el}}_!\colon\Fun(\cO^{\mathrm{el}},\Spa)\xrightarrow{\;\simeq\;}\Fun(\cP^{\mathrm{el}},\Spa).
\]
Because $L_{\Seg}f_!$ and $f^{\mathrm{el}}_!$ are inverse to $f^*$ and $(f^{\mathrm{el}})^*$, the conjugate equivalence $U_{\cP}\circ(L_{\Seg}f_!)\simeq f^{\mathrm{el}}_!\circ U_{\cO}$ and its left-adjoint mate $(L_{\Seg}f_!)\circ\Free_{\cO}\simeq\Free_{\cP}\circ f^{\mathrm{el}}_!$ exhibit $(f^{\mathrm{el}}_!,L_{\Seg}f_!)$ as an equivalence between the monadic free--forgetful adjunctions $\Free_{\cO}\dashv U_{\cO}$ and $\Free_{\cP}\dashv U_{\cP}$ (\lk{proposition.A.6.1}{Proposition\nobreakspace A.6.1\null }).
Since $f^{\mathrm{el}}_!\circ\yo\simeq\yo\circ(f^{\mathrm{el}})^{\op}$ and $f^{\mathrm{el}}$ is an equivalence, $f^{\mathrm{el}}_!$ restricts to an equivalence from the representables in $\Fun(\cO^{\mathrm{el}},\Spa)$ to those in $\Fun(\cP^{\mathrm{el}},\Spa)$.
For a small $\infty$-category $\cI$ and a polynomial monad $T$ on $\Spa^{\cI}$, the Weber pattern $\cW(T)$, its inert--active factorization system, and its elementary objects are determined intrinsically by the free--forgetful adjunction $\Spa^{\cI}\rightleftarrows\Alg_T(\Spa^{\cI})$ and the representables (\lk{section*.442}{Definition\nobreakspace 5.1.14\null \nobreakspace\textup{{\textup  {(1)}}\null }}).
Hence $L_{\Seg}f_!$ restricts to an equivalence $\overline{f}^{\op}\colon\overline{\cO}^{\op}\xrightarrow{\simeq}\overline{\cP}^{\op}$ preserving and reflecting the active--inert factorization system and elementary objects, so $\overline{f}\colon\overline{\cO}\to\overline{\cP}$ is an equivalence of algebraic patterns.
\end{proof}

\begin{proposition}[{Equivalence criterion for saturation, \cite[{Corollary~14.18}]{CH21}}]
\label{src:nerve-ch21-saturation}
For a slim extendable algebraic pattern $\cO$ (\lk{definition.5.1.12}{Definition\nobreakspace 5.1.12\null }), the saturation morphism $\sigma_{\cO}\colon\cO\to\overline{\cO}$ (\lk{section*.443}{Definition\nobreakspace 5.1.14\null \nobreakspace\textup{{\textup  {(2)}}\null }}) is an equivalence of algebraic patterns if and only if $\cO$ is saturated (\lk{section*.444}{Definition\nobreakspace 5.1.14\null \nobreakspace\textup{{\textup  {(3)}}\null }}) \cite[{Corollary~14.18}]{CH21}.
\end{proposition}
\begin{proof}[prf:nerve-ch21-saturation]
Write $L_{\Seg}\colon\Fun(\cO,\Spa)\to\Seg_{\cO}(\Spa)$ for the left adjoint to the inclusion, and $\Lambda_{\cO}=L_{\Seg}\circ\yo\colon\cO^{\op}\to\Seg_{\cO}(\Spa)$.
By \cite[{Corollary~14.8}]{CH21}, $\overline{\cO}^{\op}\hookrightarrow\Seg_{\cO}(\Spa)$ is a full subcategory and $\sigma_{\cO}^{\op}\colon\cO^{\op}\to\overline{\cO}^{\op}$ is the restriction of $\Lambda_{\cO}$ to its essential image.
Hence $\sigma_{\cO}$ is essentially surjective, and it is an equivalence of underlying $\infty$-categories if and only if $\Lambda_{\cO}$ is fully faithful.
By \cite[{Proposition~14.16}]{CH21}, $\Lambda_{\cO}$ is fully faithful if and only if $\cO$ is saturated.
In particular, if $\sigma_{\cO}$ is an equivalence of algebraic patterns, then $\cO$ is saturated.

Conversely, suppose that $\cO$ is saturated, so that $\sigma_{\cO}$ is an equivalence of underlying $\infty$-categories.
By \cite[{Corollary~14.8(iii)}]{CH21}, $\sigma_{\cO}$ preserves both inert and active morphisms.
Let $g$ be a morphism in $\cO$ with inert--active factorization $g\simeq a\circ i$, where $i\in\cO^{\mathrm{int}}$ and $a\in\cO^{\mathrm{act}}$.
If $\sigma_{\cO}(g)$ is inert, then $\sigma_{\cO}(a)$ is both active and inert in $\overline{\cO}$, hence an equivalence.
Since $\sigma_{\cO}$ is an equivalence, $a$ is an equivalence, so $g$ is inert.
If $\sigma_{\cO}(g)$ is active, then $\sigma_{\cO}(i)$ is both inert and active in $\overline{\cO}$, hence an equivalence.
Since $\sigma_{\cO}$ is an equivalence, $i$ is an equivalence, so $g$ is active.
Thus $\sigma_{\cO}$ induces equivalences $\cO^{\mathrm{int}}\xrightarrow{\simeq}\overline{\cO}^{\mathrm{int}}$ and $\cO^{\mathrm{act}}\xrightarrow{\simeq}\overline{\cO}^{\mathrm{act}}$.
By \cite[{Lemma~14.3}]{CH21} and \lk{proposition.A.6.1}{Proposition\nobreakspace A.6.1\null }, the restriction $\sigma_{\cO}|_{\cO^{\mathrm{el}}}\colon\cO^{\mathrm{el}}\to\overline{\cO}^{\mathrm{el}}$ identifies with the canonical functor $\cO^{\mathrm{el}}\to\cW(T_{\cO})^{\mathrm{el}}$, which is an equivalence by completeness of $T_{\cO}$ (\lk{proposition.A.6.5}{Proposition\nobreakspace A.6.5\null }).
Therefore $\sigma_{\cO}$ is an equivalence of algebraic patterns.
\end{proof}

\begin{proposition}[{Segal equivalences (\cite[{Proposition~6.3}]{CH21}; \cite[{Proposition~3.1.16}]{BHS25})}]
\label{src:mocc-segal-equivalence}
Let $f\colon\cO\to\cP$ be a strong Segal morphism with unique lifting of active morphisms (\lk{definition.7.4.6}{Definition\nobreakspace 7.4.6\null }), and suppose
\[
  f^{\mathrm{el}}\colon\cO^{\mathrm{el}}\xrightarrow{\simeq}\cP^{\mathrm{el}}.
\]
For every complete $\infty$-category $\cC$, right Kan extension $f_*$ preserves Segal objects, and restriction gives an adjoint equivalence
\[
  f^*\colon\Seg_{\cP}(\cC)\rightleftarrows\Seg_{\cO}(\cC)\colon f_*.
\]
\end{proposition}

\section{Monoidal infinity-categories}\label{sec:anchor-monoidal}

Monadicity identifies the computad monad.
Monoidal localization and Day convolution supply the transport of the Gray tensor product.

\begin{proposition}[{Cartesian monoids (\cite[{Proposition~4.1.2.10, p.~463}]{Lur17})}]
\label{src:ggray-ha-cartesian-monoids}
Let $\cC$ be an $\infty$-category with finite products.
Composition with $\mathrm{Cut}$ identifies $\mathrm{Assoc}$-monoids in $\cC$ with simplicial objects $X$ of $\cC$ for which the face maps $X([r])\to X(\{i-1,i\})$ ($1\leq i\leq r$) exhibit $X([r])$ as a product for every $r\geq0$ (\cite[{Definition~4.1.2.5, p.~461}]{Lur17}, \cite[{Proposition~4.1.2.10, p.~463}]{Lur17}).
For $r=0$, this condition says that $X([0])$ is final.
\end{proposition}

\begin{proposition}[{Endomorphism monads (\cite[{Proposition~4.7.3.3, p.~684}]{Lur17})}]
\label{src:nerve-ha-endomorphism-monads}
Let $F\dashv U\colon\cB\rightleftarrows\cA$ be an adjunction of $\infty$-categories with unit $\eta\colon\id_{\cB}\to UF$ and counit $\varepsilon\colon FU\to\id_{\cA}$, and let $T\in\Alg(\mathrm{End}(\cB))$ (\lk{notation.2.7.7}{Notation\nobreakspace 2.7.7\null }).
A lifting of $U$ to a left $T$-module $\overline U\in\mathrm{LMod}_T(\Fun(\cA,\cB))$ with action $a\colon TU\to U$ induces a functor $\kappa\colon\cA\to\Alg_T(\cB)$ over $\cB$, naturally with respect to precomposition on $\cA$.
This lift exhibits $T$ as the endomorphism monad of $U$ if and only if the composite $T\xrightarrow{T\eta}TUF\xrightarrow{aF}UF$ is an equivalence in $\Fun(\cB,\cB)$ (\cite[{Proposition~4.7.3.3, p.~684}]{Lur17}).
In particular, $U$ admits an endomorphism monad $T'=UF$ acting on $U$ via $U\varepsilon$ (\cite[{Lemma~4.7.3.1, p.~684}]{Lur17}).
\end{proposition}

\begin{proposition}[{Barr--Beck--Lurie monadicity (\cite[{Theorem~4.7.3.5, p.~685}]{Lur17})}]
\label{src:nerve-ha-monadicity}
Let $F\dashv U\colon\cB\rightleftarrows\cA$ be an adjunction of $\infty$-categories, and suppose a left $T$-module lift $\overline U\in\mathrm{LMod}_T(\Fun(\cA,\cB))$ exhibits $T\in\Alg(\mathrm{End}(\cB))$ as the endomorphism monad of $U$ (\lk{proposition.A.7.2}{Proposition\nobreakspace A.7.2\null }).
Then the induced comparison functor $\kappa\colon\cA\to\Alg_T(\cB)$ is an equivalence if and only if $U$ is conservative and $\cA$ admits, and $U$ preserves, geometric realizations of $U$-split simplicial objects (\cite[{Theorem~4.7.3.5, p.~685}]{Lur17}).
\end{proposition}

\begin{proposition}[{Associative Day convolution (\cite[{Proposition~4.8.1.10, p.~710}]{Lur17}, \cite[{Variant~4.8.1.11, p.~711}]{Lur17})}]
\label{src:gnerve-ha-day}
Let $\cC^\otimes\to\mathrm{Assoc}^\otimes$ be a small monoidal $\infty$-category.
By \cite[{Proposition~4.8.1.10, p.~710}]{Lur17} and \cite[{Variant~4.8.1.11, p.~711}]{Lur17} (with $\mathcal K=\varnothing$ and $\mathcal K'$ the collection of all small simplicial sets), $\PSh(\cC)$ carries an associative Day convolution monoidal structure $\otimes_{\mathrm{Day}}$ preserving small colimits separately in each variable, for which the Yoneda embedding $\yo\colon\cC\to\PSh(\cC)$ is strong monoidal.
Moreover, for every (possibly large) cocomplete monoidal $\infty$-category $\cD$ whose tensor product preserves small colimits separately in each variable, restriction along $\yo$ identifies colimit-preserving strong monoidal functors $\PSh(\cC)\to\cD$ with strong monoidal functors $\cC\to\cD$.
\end{proposition}

\begin{proposition}[{Monoidal localizations (\cite[{Proposition~2.2.1.9, p.~197}]{Lur17})}]
\label{src:gnerve-ha-localization}
Let $p\colon\cC^\otimes\to\cO^\otimes$ be a cocartesian fibration of $\infty$-operads, and let $\{L_X\colon\cC_X\to\cC_X\}_{X\in\cO}$ be a family of localization functors compatible with the $\cO$-monoidal structure (meaning that every multi-operation carries tuples of $L$-equivalences to an $L$-equivalence, including both left and right tensoring when $\cO^\otimes=\mathrm{Assoc}^\otimes$).
By \cite[{Proposition~2.2.1.9, p.~197}]{Lur17}, the full subcategory of $L$-local objects inherits an $\cO$-monoidal structure for which $L^\otimes$ is $\cO$-monoidal and left adjoint to the inclusion.
\end{proposition}

\begin{proposition}[{Full monoidal subcategories (\cite[{Proposition~2.2.1.1, p.~193}]{Lur17})}]
\label{src:gnerve-ha-monoidal}
Let $p\colon\cC^\otimes\to\cO^\otimes$ be a cocartesian fibration of $\infty$-operads, and let $\cD\hookrightarrow\cC$ be a full subcategory stable under equivalence and the $\cO$-monoidal operations.
By \cite[{Proposition~2.2.1.1, p.~193}]{Lur17}, $\cD^\otimes\to\cO^\otimes$ is a cocartesian fibration of $\infty$-operads and the inclusion $\cD^\otimes\hookrightarrow\cC^\otimes$ is $\cO$-monoidal.
\end{proposition}

\begin{proposition}[{Universal property of monoidal localizations (\cite[{Proposition~4.1.7.4, p.~486}]{Lur17})}]
\label{src:gnerve-ha-localization-uniqueness}
Let $\cC^\otimes\to\mathrm{Assoc}^\otimes$ be a small monoidal $\infty$-category, and let $W$ be a collection of morphisms of $\cC$ that contains all equivalences and is closed under homotopy, composition, and tensoring on both sides with objects of $\cC$.
By \cite[{Proposition~4.1.7.4, p.~486}]{Lur17}, there exists a monoidal functor $F\colon\cC^\otimes\to(\cC')^\otimes$ whose underlying functor exhibits $\cC'\simeq\cC[W^{-1}]$, with the following universal property.
For every monoidal $\infty$-category $\cD^\otimes\to\mathrm{Assoc}^\otimes$, precomposition with $F$ identifies the $\infty$-category of monoidal functors $(\cC')^\otimes\to\cD^\otimes$ with the full subcategory of monoidal functors $\cC^\otimes\to\cD^\otimes$ that send every morphism of $W$ to an equivalence.
In particular, the space of equivalences between two such localizations, as monoidal $\infty$-categories under $\cC^\otimes$, is contractible.
\end{proposition}

\begin{lemma}[Over-slices of a section]
\label{lem:gnerve-section-over-slices}
Let $q\colon E\to S$ be a cocartesian fibration of $\infty$-categories with a section $A\colon S\to E$.
Let $P\to S$ be the $\infty$-category over $S$ whose objects over $s$ are the arrows $\varphi\colon x\to A(s)$ of $E_s$:
\[
  P=\Fun(\Delta^1,E)\mathop{\times}_{\Fun(\Delta^1,S)\times_SE}S.
\]
Here the fibre product $\Fun(\Delta^1,S)\times_SE$ is formed along evaluation at $1$, and $S$ maps to it by $s\mapsto(\id_s,A(s))$.
\begin{enumerate}[label=\textup{(\roman*)}]
  \item\ilb{item:gnerve-section-over-slices-cocartesian}
    The functor $P\to S$ is a cocartesian fibration with fibres $(E_s)_{/A(s)}$, and an arrow of $P$ is cocartesian over $S$ if and only if its image in $E$ is.
    Transport along $\alpha\colon s\to t$ sends $\varphi\colon x\to A(s)$ to the arrow $\psi\colon\alpha_!x\to A(t)$ whose composite with the cocartesian lift $x\to\alpha_!x$ is $A(\alpha)\varphi$.
  \item\ilb{item:gnerve-section-over-slices-transport}
    If $A(\alpha)$ is cocartesian, then $\alpha_!A(s)\simeq A(t)$, and transport along $\alpha$ is the functor $(E_s)_{/A(s)}\to(E_t)_{/A(t)}$ induced by $\alpha_!$.
\end{enumerate}
\end{lemma}
\begin{proof}[prf:gnerve-section-over-slices]
Let $\varphi\colon x\to A(s)$ and $\psi\colon y\to A(t)$ be objects of $P$.
For an arrow $\alpha\colon s\to t$ of $S$, write $\Map^\alpha$ for the space of arrows over $\alpha$.
The mapping spaces of an arrow category give
\begin{equation}\label{eq:gnerve-section-over-slices}
  \Map^\alpha_P(\varphi,\psi)\simeq
  \Map^\alpha_E(x,y)\mathop{\times}_{\Map^\alpha_E(x,A(t))}\{A(\alpha)\varphi\},
\end{equation}
where $\Map^\alpha_E(x,y)\to\Map^\alpha_E(x,A(t))$ is composition with $\psi$.

Let $g\colon\varphi\to\psi$ be an arrow of $P$ over $\alpha$ whose image $\overline g\colon x\to y$ is $q$-cocartesian.
For every $\beta\colon t\to u$ and every object $z\to A(u)$ of $P$, composition with $\overline g$ gives equivalences
\[
  \Map^\beta_E(y,z)\simeq\Map^{\beta\alpha}_E(x,z),
  \qquad
  \Map^\beta_E(y,A(u))\simeq\Map^{\beta\alpha}_E(x,A(u)).
\]
The second one carries $A(\beta)\psi$ to $A(\beta)\psi\overline g\simeq A(\beta\alpha)\varphi$.
By~\lk{equation.A.9}{Equation\nobreakspace A.9\null }, $g$ is cocartesian over $S$.

For all $\varphi$ and $\alpha$, let $\overline g\colon x\to\alpha_!x$ be a $q$-cocartesian lift, and let $\psi\colon\alpha_!x\to A(t)$ be the arrow of $E_t$ with $\psi\overline g\simeq A(\alpha)\varphi$.
By~\lk{equation.A.9}{Equation\nobreakspace A.9\null }, $\overline g$ underlies an arrow $\varphi\to\psi$ of $P$ over $\alpha$, which is cocartesian.
Hence $P\to S$ is a cocartesian fibration.
Cocartesian lifts are unique up to equivalence, so the image in $E$ of every cocartesian arrow of $P$ is $q$-cocartesian.
This proves~\lk{section*.3102}{\textup{{\textup  {(i)}}\null }}.

Suppose now that $A(\alpha)$ is $q$-cocartesian.
Let $Y\hookrightarrow\Fun(\Delta^1,E)$ be the full simplicial subset spanned by the $q$-cocartesian edges.
Because $q$ is a cocartesian fibration, applying \cite[{Proposition~5.2.1.3, \href{https://kerodon.net/tag/01VK}{Tag\nobreakspace 01VK}}]{Lur18} to $q^{\op}$ and passing to opposites shows that the restriction map
\[
  \theta_0\colon Y\longrightarrow\Fun(\Delta^1,S)\mathop{\times}_{\Fun(\{0\},S)}\Fun(\{0\},E)
\]
is a trivial Kan fibration.
Since $A(\alpha)$ lies in $Y$ and $\{A(s)\}\mono E_s$ is a monomorphism, lifting the map $E_s\to\Fun(\Delta^1,S)\times_{\Fun(\{0\},S)}\Fun(\{0\},E)$ sending $x\mapsto(\alpha,x)$ against $\theta_0$ produces a functor $\widehat T\colon E_s\to Y$ with $\widehat T(A(s))=A(\alpha)$.
Its adjoint $T\colon E_s\times\Delta^1\to E$ lies over $\alpha\colon\Delta^1\to S$, restricts to the fibre inclusion $E_s\to E$ on $E_s\times\{0\}$, restricts to $A\circ\alpha$ on $\{A(s)\}\times\Delta^1$, and sends $\{x\}\times\Delta^1$ to a $q$-cocartesian edge for every $x\in E_s$.
Hence $T$ witnesses $f:=T|_{E_s\times\{1\}}\colon E_s\to E_t$ as a covariant transport functor $\alpha_!$ along $\alpha$ (\cite[{Definition~5.2.2.4, \href{https://kerodon.net/tag/019N}{Tag\nobreakspace 019N}}]{Lur18}, \cite[{Proposition~5.2.2.8, \href{https://kerodon.net/tag/01VS}{Tag\nobreakspace 01VS}}]{Lur18}), with $f(A(s))=A(t)$ and hence $\alpha_!A(s)\simeq A(t)$.

Write $P_s=\Fun(\Delta^1,E_s)\times_{\ev_1,\,E_s}\{A(s)\}=(E_s)_{/A(s)}$ and $P_t=(E_t)_{/A(t)}$, and consider the composite
\[
  \widetilde T\colon P_s\times\Delta^1
  \longrightarrow\Fun(\Delta^1,E_s)\times\Delta^1
  \xrightarrow{\ \id\times\const\ }
  \Fun(\Delta^1,E_s\times\Delta^1)
  \xrightarrow{\ T_*\ }
  \Fun(\Delta^1,E).
\]
Because $q\circ T=\alpha\circ\pr_{\Delta^1}$ and $T|_{\{A(s)\}\times\Delta^1}=A\circ\alpha$, the projections of $\widetilde T$ to $\Fun(\Delta^1,S)$ and along $\ev_1\colon\Fun(\Delta^1,E)\to E$ equal $\const\circ\alpha\circ\pr_{\Delta^1}$ and $A\circ\alpha\circ\pr_{\Delta^1}$.
Hence $\widetilde T$ defines a functor $\overline T\colon P_s\times\Delta^1\to P$ over $\alpha\colon\Delta^1\to S$.
Its restriction to $P_s\times\{0\}$ is the fibre inclusion $P_s\to P$, and its restriction to $P_s\times\{1\}$ is the slice functor $(E_s)_{/A(s)}\to(E_t)_{/A(t)}$ induced by $f$.
For every vertex $\varphi\colon x\to A(s)$ of $P_s$, the image of the edge $\overline T(\varphi,-)$ under $\ev_0\colon P\to E$ is the $q$-cocartesian edge $T(x,-)$, so $\overline T(\varphi,-)$ is cocartesian over $S$ by~\lk{section*.3102}{\textup{{\textup  {(i)}}\null }}.
Therefore $\overline T$ exhibits the functor $(E_s)_{/A(s)}\to(E_t)_{/A(t)}$ induced by $f\simeq\alpha_!$ as covariant transport for $P\to S$ along $\alpha$ (\cite[{Definition~5.2.2.4, \href{https://kerodon.net/tag/019N}{Tag\nobreakspace 019N}}]{Lur18}, \cite[{Proposition~5.2.2.8, \href{https://kerodon.net/tag/01VS}{Tag\nobreakspace 01VS}}]{Lur18}), proving~\lk{section*.3103}{\textup{{\textup  {(ii)}}\null }}.
\end{proof}

\begin{proposition}[{Operadic over-slices (\cite[{Theorem~2.2.2.4, p.~201}]{Lur17})}]
\label{src:gnerve-ha-operadic-slices}
Let $\cO^\otimes$ be an $\infty$-operad, let $q\colon\cC^\otimes\to\cO^\otimes$ be a cocartesian fibration of $\infty$-operads, and let $A\in\Alg_{/\cO}(\cC)$.
The operadic over-slice $\cC^\otimes_{/A\cO}\to\cO^\otimes$ of \cite[{Definition~2.2.2.1, p.~200}]{Lur17} and \cite[{Theorem~2.2.2.4, p.~201}]{Lur17} is a cocartesian fibration of $\infty$-operads with fibres $(\cC_X)_{/A(X)}$.
\end{proposition}
\begin{proof}[prf:gnerve-ha-operadic-slices]
By definition, the operadic over-slice is the $\infty$-category $P\to S$ of \lk{lemma.A.7.8}{Lemma\nobreakspace A.7.8\null } for $E=\cC^\otimes$, $S=\cO^\otimes$, and the section $A$.
Hence it is a cocartesian fibration with the stated fibres.
Let $X\in\cO^\otimes$ lie over $\langle r\rangle$, and let $X\to X_i$ for $1\leq i\leq r$ be the inert arrows over the projections $\langle r\rangle\to\langle1\rangle$.
Since $A$ preserves inert arrows, the arrows $A(X)\to A(X_i)$ are $q$-cocartesian.
By \lk{section*.3103}{Lemma\nobreakspace A.7.8\null \nobreakspace\textup{{\textup  {(ii)}}\null }}, transport along the arrows $X\to X_i$ is the functor
\[
  (\cC_X)_{/A(X)}\longrightarrow\prod_{i=1}^r(\cC_{X_i})_{/A(X_i)}
\]
induced by the equivalence $\cC_X\simeq\prod_i\cC_{X_i}$.
Hence it is an equivalence.
By \cite[{Proposition~2.1.2.12, p.~180}]{Lur17} and \cite[{Definition~2.1.2.13, p.~182}]{Lur17}, $P\to S$ is a cocartesian fibration of $\infty$-operads.
\end{proof}

\begin{proposition}[{Cocartesian edges in operadic over-slices (compare \cite[{Lemma~2.2.2.9, p.~204}]{Lur17})}]
\label{src:gnerve-ha-operadic-slice-cocartesian}
Let $\cO^\otimes$ be an $\infty$-operad, let $q\colon\cC^\otimes\to\cO^\otimes$ be a cocartesian fibration of $\infty$-operads, and let $A\in\Alg_{/\cO}(\cC)$ (\lk{proposition.A.7.9}{Proposition\nobreakspace A.7.9\null }).
An edge of $\cC^\otimes_{/A\cO}$ is cocartesian over $\cO^\otimes$ if and only if its image in $\cC^\otimes$ is cocartesian over $\cO^\otimes$.
This is \lk{section*.3102}{Lemma\nobreakspace A.7.8\null \nobreakspace\textup{{\textup  {(i)}}\null }} for the section $A$, which also describes the transport of $\cC^\otimes_{/A\cO}$ along every arrow of $\cO^\otimes$.
\end{proposition}

\begin{proposition}[{Fibrewise opposites of $\cO$-monoidal $\infty$-categories (\cite[{Remark~2.4.2.7, p.~294}]{Lur17})}]
\label{src:gnerve-ha-fibrewise-opposites}
Let $\cO^\otimes$ be an $\infty$-operad, and let $q\colon\cC^\otimes\to\cO^\otimes$ be a small $\cO$-monoidal $\infty$-category.
By \cite[{Definition~2.4.2.1 and Example~2.4.2.4, p.~293}]{Lur17}, $q$ is classified by an $\cO$-monoid $M\colon\cO^\otimes\to\CatInf$, a functor that satisfies product conditions.
The opposite-category involution of $\CatInf$ (\cite[{Construction~8.6.7.6, \href{https://kerodon.net/tag/04FE}{Tag\nobreakspace 04FE}}]{Lur18}, \cite[{Proposition~8.6.7.9, \href{https://kerodon.net/tag/04FH}{Tag\nobreakspace 04FH}}]{Lur18}) preserves products, so it carries $M$ to an $\cO$-monoid $M^{\op}$, as in \cite[{Remark~2.4.2.7, p.~294}]{Lur17}.
The fibration that $M^{\op}$ classifies is an $\cO$-monoidal $\infty$-category $q^{\op}\colon(\cC^{\op})^\otimes\to\cO^\otimes$ with fibres $(\cC_X)^{\op}$ (\cite[{Proposition~8.6.7.12, \href{https://kerodon.net/tag/04FL}{Tag\nobreakspace 04FL}}]{Lur18}, \cite[{Remark~8.6.4.5, \href{https://kerodon.net/tag/04D5}{Tag\nobreakspace 04D5}}]{Lur18}).
Together with the identification of its classifying functor with $M^{\op}$, it is unique up to contractible choice.
For large fibres, the same holds in a larger universe.
\end{proposition}

\section{Suspension and Gray products}\label{sec:anchor-omega-gray}

The operations on molecules use suspension and the Gray product.
Steiner complexes provide the strict comparison.

\begin{proposition}[{Steiner's tensor product and the strict Gray product (\cite[{Example~3.10 and Proposition~7.2}]{Ste04})}]
\label{src:gray-campion-steiner-tensor}
Use \lk{notation.4.3.23}{Notation\nobreakspace 4.3.23\null }.
For all $K,L\in\mathsf{ADC}$ and all homogeneous $x\in K$, $y\in L$, the tensor product $K\otimes L$ has grading $(K\otimes L)_k=\bigoplus_{p+q=k}K_p\otimes L_q$, Koszul differential
\[
  d(x\otimes y)=dx\otimes y+(-1)^{\deg(x)}x\otimes dy
\]
with $dx=0$ when $\deg(x)=0$, augmentation $\epsilon(x\otimes y)=(\epsilon x)(\epsilon y)$ for $\deg(x)=\deg(y)=0$, positive submonoids $(K\otimes L)^*_k$ generated by the $x\otimes y$ with $x\in K^*_p$ and $y\in L^*_{k-p}$, and unit $G[0]$.
If $K$ and $L$ have bases $A$ and $B$, then $K\otimes L$ has basis $\{a\otimes b\}$ with atom formula
\[
  \langle a\otimes b\rangle^\alpha_j
  =\sum_{i=0}^j\langle a\rangle^\alpha_i\otimes\langle b\rangle^{(-1)^i\alpha}_{j-i},
\]
and this basis is unital, respectively strongly loop-free, when $A$ and $B$ are \cite[{Example~3.10}]{Ste04}.
Via $\lambda\dashv\nu$, this transports to a monoidal structure $C\otimes D=\nu(\lambda C\otimes\lambda D)$ on strict $\omega$-categories with strongly loop-free atomic bases \cite[{Proposition~7.2}]{Ste04}, identifying with the restriction of the strict Gray tensor product of strict $\omega$-categories in this factor order (\cite[{Th\'eor\`eme~A.15 and \S A.16}]{AM20}, \cite[{Theorem~2.10 and \S2.11}]{AL20}).
Campion uses this strict product on the monoidally suitable site of finite, unital, strongly loop-free Steiner complexes (\cite[{Example~3.2}]{Cam23b}; see \lk{proposition.4.3.11}{Proposition\nobreakspace 4.3.11\null } for the cylinder orientation).
On the two interval edges, $d(e\otimes e)$ has positive part $1\otimes e+e\otimes0$ and negative part $0\otimes e+e\otimes1$.
\end{proposition}

\begin{proposition}[{Loop-free unital bases in augmented directed complexes (\cite[{Definitions~3.1, 3.2, 3.4--3.6, and Proposition~3.7}]{Ste04})}]
\label{src:gnerve-steiner-bases}
Use \lk{notation.4.3.23}{Notation\nobreakspace 4.3.23\null }, writing $\partial$ for the chain differential of $K\in\mathsf{ADC}$.
\begin{enumerate}[label=\textup{(\roman*)}]
  \item\ilb{item:gnerve-steiner-bases-decomp}
    A \emph{basis} of $K$ is a subset $B\subseteq\bigsqcup_{k\geq0}K_k$ such that, for every $k\geq0$, $K_k$ is a free abelian group on $B\cap K_k$ and $K^*_k$ is the submonoid generated by $B\cap K_k$ \cite[{Definition~3.1}]{Ste04}.
    Ordering $K_k$ by $x\leq y\iff y-x\in K^*_k$ makes $K_k$ a lattice with meet $\wedge$, whose minimal nonzero elements in $K^*_k$ are $B\cap K_k$.
    For every $k\geq1$ and every $x\in K_k$, there is a unique decomposition $\partial x=\partial^+x-\partial^-x$ with $\partial^-x,\partial^+x\in K^*_{k-1}$ and $\partial^-x\wedge\partial^+x=0$.
  \item\ilb{item:gnerve-steiner-bases-atoms}
    For every $b\in B$, the associated \emph{atom} $\langle b\rangle$ is defined by downward recursion: $\langle b\rangle^\alpha_k=0$ for $k>\deg b$, $\langle b\rangle^\alpha_{\deg b}=b$, and $\langle b\rangle^\alpha_k=\partial^\alpha\langle b\rangle^\alpha_{k+1}$ for $0\leq k<\deg b$ ($\alpha\in\{-,+\}$), satisfying $\langle b\rangle^-_k\wedge\langle b\rangle^+_k=0$ for $0\leq k<\deg b$ \cite[{Definition~3.2}]{Ste04}.
    The basis $B$ is \emph{unital} if $\epsilon\langle b\rangle^-_0=\epsilon\langle b\rangle^+_0=1$ for every $b\in B$, in which case $\langle b\rangle\in\nu K$ \cite[{Definition~3.4}]{Ste04}.
  \item\ilb{item:gnerve-steiner-bases-loop-free}
    The basis $B$ is \emph{loop-free} if there exist partial orders $\leq_0,\leq_1,\ldots$ on $B$ such that $a<_nb$ whenever $\langle a\rangle^+_n\wedge\langle b\rangle^-_n>0$ and $\deg a,\deg b>n$ \cite[{Definition~3.5}]{Ste04}.
    It is \emph{strongly loop-free} if there exists a partial order $\leq_{\N}$ on $B$ such that $a<_{\N}b$ whenever $\deg b=\deg a+1$ with $a\leq\partial^-b$ or $\deg a=\deg b+1$ with $\partial^+a\geq b$ \cite[{Definition~3.6}]{Ste04}; every strongly loop-free basis is loop-free \cite[{Proposition~3.7}]{Ste04}.
\end{enumerate}
\end{proposition}

\begin{proposition}[{Steiner's equivalence for loop-free directed complexes (\cite[{Theorems~5.6 and~5.11}]{Ste04})}]
\label{src:gnerve-steiner}
Use \lk{notation.4.3.23}{Notation\nobreakspace 4.3.23\null } and \lk{proposition.A.8.2}{Proposition\nobreakspace A.8.2\null }.
The adjunction $\lambda\dashv\nu$ restricts to adjoint equivalences between strict $\omega$-categories with loop-free (respectively strongly loop-free) atomic bases and augmented directed complexes with loop-free (respectively strongly loop-free) unital bases \cite[{Theorem~5.11}]{Ste04}.
For every augmented directed complex $K$ with a loop-free unital basis, the atomic basis of $\nu K$ consists of its atoms $\langle b\rangle$, which composition-generate $\nu K$, and the counit $\lambda\nu K\to K$ is an isomorphism \cite[{Theorem~5.6}]{Ste04}.
\end{proposition}

\begin{proposition}[{Steiner's cube complexes (\cite[{Example~3.10}]{Ste04})}]
\label{src:gnerve-steiner-cubes}
Let $G[k]$ be Steiner's $k$-globe complex (\lk{section*.395}{Proposition\nobreakspace 4.3.25\null \nobreakspace\textup{{\textup  {(i)}}\null }}); in particular, $G[0]$ is the unit of the tensor product on $\mathsf{ADC}$ (\lk{proposition.A.8.1}{Proposition\nobreakspace A.8.1\null }), and $G[1]$ has basis $\{0,1,e\}$ with $\partial e=1-0$.
For every $n\geq0$, the $n$-cube complex $Q[n]:=G[1]^{\otimes n}$ has strongly loop-free unital basis $\{0,1,e\}^n$ \cite[{Example~3.10}]{Ste04}.
\end{proposition}

\begin{proposition}[Basis-subset determination {\cite[{Theorem~6.2(iii)}]{Ste04}}]
\label{src:gnerve-steiner-basis}
For every augmented directed complex $K$ with a loop-free unital basis (\lk{proposition.A.8.2}{Proposition\nobreakspace A.8.2\null }) and every $x\in\nu K$, each term $x^\alpha_j$ is a sum of distinct $j$-basis elements with coefficient~$1$, so $x$ is uniquely determined by the family of signed basis-element subsets supporting $x^\alpha_j$.
\end{proposition}

\begin{proposition}[Ara--Maltsiniotis's suspension-cylinder pushout {\cite[{Corollaire~B.6.6}]{AM20}}]
\label{src:gorient-am-suspension}
Write $\otimes$ for the strict Gray product in Steiner's orientation (\lk{proposition.A.8.1}{Proposition\nobreakspace A.8.1\null }), $C^{\circ}$ for the total dual, and $\Sigma C$ for the suspension with objects $0,1$ and hom $C$ from $0$ to $1$.
For every strict $\omega$-category $C$ there is an isomorphism, natural in $C$,
\[
  \Sigma(C^{\circ})\;\cong\;c_0\amalg_{C}\bigl(c_1\otimes C\bigr)\amalg_{C}c_0,
\]
where the two maps $C\to c_1\otimes C$ are the inclusions of the ends $\{0\}\otimes C$ and $\{1\}\otimes C$.
\end{proposition}

\begin{proposition}[Campion's lax Gray tensor product]
\label{src:opmol-campion-gray}
Under \lk{proposition.4.3.6}{Proposition\nobreakspace 4.3.6\null }, $\Seg(\Theta)=\Cat_\omega^{\mathrm{inc}}$ and $\Catn{\omega}=\Cat_\omega$ carry monoidal biclosed Gray tensor products $(\Seg(\Theta),\otimes^{\mathrm{Cam}},c_0)$ and $(\Catn{\omega},\otimes^{\mathrm{Cam}},c_0)$ such that $\Luniv\colon(\Seg(\Theta),\otimes^{\mathrm{Cam}},c_0)\to(\Catn{\omega},\otimes^{\mathrm{Cam}},c_0)$ is strong monoidal and $\otimes^{\mathrm{Cam}}$ preserves small colimits separately in each variable.
In particular, $[m]\otimes^{\mathrm{Cam}}(-)$ ($[m]\in\Delta$) preserves small colimits and is functorial in $[m]\in\Delta$ with endpoints $[0]\to[m]$ and crushing $[m]\to[0]$.
Campion's strict Gray product uses Steiner's chain differential in the same factor order as Steiner and Ara--Maltsiniotis (\lk{proposition.A.8.1}{Proposition\nobreakspace A.8.1\null }), for which the strict suspension pushouts are those of \lk{proposition.4.3.11}{Proposition\nobreakspace 4.3.11\null }; the right-interval suspension pushout in $\Seg(\Theta)$ and $\Catn{\omega}$ is proved in \lk{lemma.4.3.12}{Lemma\nobreakspace 4.3.12\null } and \lk{lemma.4.3.16}{Lemma\nobreakspace 4.3.16\null }.
\end{proposition}
\begin{proof}[prf:opmol-campion-gray]
The monoidal biclosed structure $(\Seg(\Theta),\otimes^{\mathrm{Cam}},c_0)$ preserving small colimits separately in each variable and extending Steiner's strict Gray product on finite, unital, strongly loop-free Steiner complexes in Steiner's factor order is \lk{section*.3093}{Proposition\nobreakspace A.3.23\null \nobreakspace\textup{{\textup  {(iv)}}\null }} (via \lk{lemma.A.3.22}{Lemma\nobreakspace A.3.22\null } and \lk{proposition.A.8.1}{Proposition\nobreakspace A.8.1\null }).
By \lk{section*.3022}{Lemma\nobreakspace 25.6.28\null \nobreakspace\textup{{\textup  {(i)}}\null }}, $\Catn{\omega}=\Cat_\omega^{\mathrm{inc}<0}$ is an exponential ideal in $\Seg(\Theta)$, so $\Luniv$ is strong monoidal onto the reflected monoidal biclosed structure $(\Catn{\omega},\otimes^{\mathrm{Cam}},c_0)$.
Because both products are biclosed, each preserves small colimits separately in each variable \cite[{Corollary~7.1.4.28, \href{https://kerodon.net/tag/02KE}{Tag\nobreakspace 02KE}}]{Lur18}.
Since $\Delta\hookrightarrow\Theta\hookrightarrow\Catn{\omega}$ (\lk{proposition.4.3.6}{Proposition\nobreakspace 4.3.6\null }), $[m]\otimes^{\mathrm{Cam}}(-)$ is functorial in $[m]\in\Delta$ with endpoints $[0]\to[m]$ and crushing $[m]\to[0]$.
\end{proof}

\needspace{5\baselineskip}
\begin{proposition}[Campion's uniqueness theorems {\cite[{Theorem~4.1}]{Cam23b}}]
\label{src:gbridge-cam23b-gray-unique}
\nn{}
Use \lk{proposition.A.3.23}{Proposition\nobreakspace A.3.23\null }.
\begin{enumerate}[label=\textup{(\roman*)}]
  \item\ilb{item:gbridge-cam23b-gray-unique-dense}
    The full subcategory $\square\hookrightarrow\Cat_\omega^{\mathrm{inc}}$ is dense, and for every reflective localization $L_S\colon\Cat_\omega^{\mathrm{inc}}\to L_S\Cat_\omega^{\mathrm{inc}}$ the canonical functor $\square\to L_S\Cat_\omega^{\mathrm{inc}}$ and hence the full subcategory spanned by its essential image $L_S(\square)$ are dense, in particular in $\Cat_\omega$, $\Cat_N^{\mathrm{inc}}$, and $\Cat_N$ (\cite[{Corollary~2.6}]{Cam22}, \cite[{Corollary~2.7}]{Cam22}).
    Here $\Theta$ embeds in the idempotent completion $\widetilde\square$ of $\square$ in $\StrCat_\omega$ \cite[{Corollary~2.4}]{Cam22}.
  \item\ilb{item:gbridge-cam23b-gray-unique-a}
    Let $L_S\Cat_\omega^{\mathrm{inc}}\hookrightarrow\Cat_\omega^{\mathrm{inc}}$ be an exponential ideal for $\otimes^{\mathrm{Cam}}$ (including $L_S=\id$), with reflected monoidal biclosed product $\otimes_S$.
    The canonical functor $\square\to L_S\Cat_\omega^{\mathrm{inc}}$ is strong monoidal for the strict Gray product and $\otimes_S$, and $\otimes_S$ is the unique monoidal biclosed structure on $L_S\Cat_\omega^{\mathrm{inc}}$ for which the canonical functor admits a strong monoidal structure \cite[{Theorem~4.1}]{Cam23b}.
    Uniqueness means: if $\otimes'$ is monoidal biclosed and the canonical functor is strong monoidal into $\otimes'$, then $\id$ underlies a monoidal equivalence $(L_S\Cat_\omega^{\mathrm{inc}},\otimes_S)\simeq(L_S\Cat_\omega^{\mathrm{inc}},\otimes')$.
  \item\ilb{item:gbridge-cam23b-gray-unique-c}
    For every such exponential ideal $L_S\Cat_\omega^{\mathrm{inc}}$ and every monoidal biclosed cocomplete $\cE$, restriction along the canonical functor is fully faithful from cocontinuous strong monoidal functors $L_S\Cat_\omega^{\mathrm{inc}}\to\cE$ to strong monoidal functors $\square\to\cE$, with essential image those whose underlying functor extends cocontinuously \cite[{Theorem~4.1(1)}]{Cam23b}.
\end{enumerate}
\end{proposition}
\begin{proof}[prf:gbridge-cam23b-gray-unique]
Let $j\colon\square\hookrightarrow\Cat_\omega^{\mathrm{inc}}$ be the canonical strong monoidal cube functor (\lk{section*.3092}{Proposition\nobreakspace A.3.23\null \nobreakspace\textup{{\textup  {(iii)}}\null }}, \lk{section*.3093}{Proposition\nobreakspace A.3.23\null \nobreakspace\textup{{\textup  {(iv)}}\null }}).

\emph{Assertion~\lk{section*.3110}{\textup{{\textup  {(i)}}\null }}.}
Density of $j\colon\square\hookrightarrow\Cat_\omega^{\mathrm{inc}}$ is \cite[{Corollary~2.6}]{Cam22}, resting on $\Theta\hookrightarrow\widetilde\square$ \cite[{Corollary~2.4}]{Cam22}.
For every reflective localization $L_S\colon\Cat_\omega^{\mathrm{inc}}\rightleftarrows L_S\Cat_\omega^{\mathrm{inc}}\colon i_S$, the restricted Yoneda functor $L_S\Cat_\omega^{\mathrm{inc}}\to\PSh(\square)$ along $L_S\circ j$, sending $X$ to $\Map_{L_S\Cat_\omega^{\mathrm{inc}}}(L_S(j(-)),X)\simeq\Map_{\Cat_\omega^{\mathrm{inc}}}(j(-),i_SX)$, is the composite of the fully faithful embedding $i_S$ with the fully faithful restricted Yoneda functor $N_\square\colon\Cat_\omega^{\mathrm{inc}}\hookrightarrow\PSh(\square)$ (\cite[{Proposition~8.4.1.22, \href{https://kerodon.net/tag/03VX}{Tag\nobreakspace 03VX}}]{Lur18}), hence is fully faithful.
By \cite[{Proposition~8.4.1.22, \href{https://kerodon.net/tag/03VX}{Tag\nobreakspace 03VX}}]{Lur18}, the canonical functor $L_S\circ j\colon\square\to L_S\Cat_\omega^{\mathrm{inc}}$ is dense (\cite[{Corollary~2.7}]{Cam22}), and hence so is the full subcategory spanned by its essential image $L_S(\square)$ (\cite[{Proposition~8.4.1.23, \href{https://kerodon.net/tag/03VZ}{Tag\nobreakspace 03VZ}}]{Lur18}).

\emph{Assertion~\lk{section*.3112}{\textup{{\textup  {(iii)}}\null }}.}
Let $L_S\colon\Cat_\omega^{\mathrm{inc}}\rightleftarrows L_S\Cat_\omega^{\mathrm{inc}}\colon i_S$ be a reflective localization onto an exponential ideal for $\otimes^{\mathrm{Cam}}$.
Then $L_S\Cat_\omega^{\mathrm{inc}}$ is cocomplete (\cite[{Corollary~7.1.4.29, \href{https://kerodon.net/tag/04JW}{Tag\nobreakspace 04JW}}]{Lur18}).
By biclosed adjunction, $L_S$-equivalences are stable under tensoring on both sides, so $L_S$ is strong monoidal onto the reflected monoidal biclosed structure $\otimes_S$ (\lk{proposition.A.7.5}{Proposition\nobreakspace A.7.5\null }), which preserves small colimits separately in each variable \cite[{Corollary~7.1.4.28, \href{https://kerodon.net/tag/02KE}{Tag\nobreakspace 02KE}}]{Lur18}.
By \lk{proposition.A.7.4}{Proposition\nobreakspace A.7.4\null }, $j$ extends to a colimit-preserving strong monoidal functor $L_\square\colon(\PSh(\square),\hat\otimes)\to(\Cat_\omega^{\mathrm{inc}},\otimes^{\mathrm{Cam}})$ whose right adjoint is the fully faithful restricted Yoneda functor $N_\square$.
By~\lk{section*.3110}{\textup{{\textup  {(i)}}\null }}, the right adjoint $R:=N_\square\circ i_S$ of $L:=L_S\circ L_\square$ is fully faithful, so $L\colon(\PSh(\square),\hat\otimes)\to(L_S\Cat_\omega^{\mathrm{inc}},\otimes_S)$ is a strong monoidal reflective localization.
Let $W$ be the class of $L$-equivalences in $\PSh(\square)$.
Because $L$ is a reflective localization, it exhibits $L_S\Cat_\omega^{\mathrm{inc}}\simeq\PSh(\square)[W^{-1}]$ (\cite[{Proposition~6.3.3.3, \href{https://kerodon.net/tag/04JH}{Tag\nobreakspace 04JH}}]{Lur18}, \cite[{Proposition~6.3.3.7, \href{https://kerodon.net/tag/04JL}{Tag\nobreakspace 04JL}}]{Lur18}).
Moreover, for every cocomplete $\infty$-category $\cD$, a functor $G\colon L_S\Cat_\omega^{\mathrm{inc}}\to\cD$ preserves small colimits if and only if $G\circ L$ does: if $G$ preserves small colimits then so does $G\circ L$ because $L$ is a left adjoint (\cite[{Corollary~7.1.4.28, \href{https://kerodon.net/tag/02KE}{Tag\nobreakspace 02KE}}]{Lur18}), while conversely every small diagram $u\colon K\to L_S\Cat_\omega^{\mathrm{inc}}$ satisfies $u\simeq L\circ R\circ u$, so its colimit in $L_S\Cat_\omega^{\mathrm{inc}}$ is the $L$-image of the colimit of $R\circ u$ in $\PSh(\square)$ (\cite[{Corollary~7.1.4.28, \href{https://kerodon.net/tag/02KE}{Tag\nobreakspace 02KE}}]{Lur18}, \cite[{Corollary~7.1.4.29, \href{https://kerodon.net/tag/04JW}{Tag\nobreakspace 04JW}}]{Lur18}) and is therefore preserved by $G$ whenever $G\circ L$ preserves small colimits.
Combined with \cite[{Theorem~8.4.0.3, \href{https://kerodon.net/tag/03W9}{Tag\nobreakspace 03W9}}]{Lur18}, precomposition with $L\circ\yo_\square\simeq L_S\circ j$ therefore induces a fully faithful functor
\[
  \Fun^{\mathrm{cocts}}(L_S\Cat_\omega^{\mathrm{inc}},\cD)
  \hookrightarrow
  \Fun^{\mathrm{cocts}}(\PSh(\square),\cD)
  \xrightarrow{\;\simeq\;}
  \Fun(\square,\cD)
\]
whose essential image consists of those functors $\square\to\cD$ whose cocontinuous extension $\PSh(\square)\to\cD$ inverts $W$.
Now let $\cE$ be a monoidal biclosed cocomplete $\infty$-category, so that its tensor product preserves small colimits separately in each variable \cite[{Corollary~7.1.4.28, \href{https://kerodon.net/tag/02KE}{Tag\nobreakspace 02KE}}]{Lur18}.
Because $L$ is strong monoidal, $W$ contains all equivalences and is closed under homotopy, composition, and tensoring on both sides in $\PSh(\square)$.
Let $F_W\colon(\PSh(\square),\hat\otimes)\to(\cC',\otimes_W)$ be the monoidal localization at $W$ given by \lk{proposition.A.7.7}{Proposition\nobreakspace A.7.7\null } (applied in a larger universe).
Because $L$ is strong monoidal and inverts $W$, it factors through $F_W$ via a strong monoidal functor $\Phi\colon(\cC',\otimes_W)\to(L_S\Cat_\omega^{\mathrm{inc}},\otimes_S)$; since both $F_W$ and $L$ exhibit localizations of $\PSh(\square)$ at $W$, the underlying functor of $\Phi$ is an equivalence, so $\Phi$ is a monoidal equivalence (\cite[{dual of Proposition~5.1.7.15, \href{https://kerodon.net/tag/028B}{Tag\nobreakspace 028B}}]{Lur18}).
Thus precomposition with $L$ identifies $\Fun_{E_1}^{\mathrm{strong}}(L_S\Cat_\omega^{\mathrm{inc}},\cE)$ with the full subcategory of $\Fun_{E_1}^{\mathrm{strong}}(\PSh(\square),\cE)$ inverting $W$.
By the cocontinuity criterion above and \lk{proposition.A.7.4}{Proposition\nobreakspace A.7.4\null }, precomposition with $L\circ\yo_\square\simeq L_S\circ j$ restricts to a fully faithful functor
\[
  \Fun_{E_1}^{\mathrm{strong},\mathrm{cocts}}(L_S\Cat_\omega^{\mathrm{inc}},\cE)
  \hookrightarrow
  \Fun_{E_1}^{\mathrm{strong},\mathrm{cocts}}(\PSh(\square),\cE)
  \xrightarrow{\;\simeq\;}
  \Fun_{E_1}^{\mathrm{strong}}(\square,\cE)
\]
whose essential image consists of those strong monoidal functors $\square\to\cE$ whose Day extension $\PSh(\square)\to\cE$ inverts $W$, which by the underlying-functor identification above is equivalent to requiring that the underlying functor $\square\to\cE$ extends along $L_S\circ j$ to a cocontinuous functor $L_S\Cat_\omega^{\mathrm{inc}}\to\cE$.

\emph{Assertion~\lk{section*.3111}{\textup{{\textup  {(ii)}}\null }}.}
The composite $L_S\circ j\colon\square\to L_S\Cat_\omega^{\mathrm{inc}}$ is strong monoidal because $j$ and $L_S$ are.
Suppose $\otimes'$ is another monoidal biclosed structure on $L_S\Cat_\omega^{\mathrm{inc}}$ for which $L_S\circ j$ admits a strong monoidal structure.
Its underlying functor extends cocontinuously along $L_S\circ j$ by $\id_{L_S\Cat_\omega^{\mathrm{inc}}}$, so~\lk{section*.3112}{\textup{{\textup  {(iii)}}\null }} yields a cocontinuous strong monoidal functor $F\colon(L_S\Cat_\omega^{\mathrm{inc}},\otimes_S)\to(L_S\Cat_\omega^{\mathrm{inc}},\otimes')$ with $F\circ L_S\circ j\simeq L_S\circ j$.
Because precomposition with $L_S\circ j\simeq L\circ\yo_\square$ is fully faithful on $\Fun^{\mathrm{cocts}}(L_S\Cat_\omega^{\mathrm{inc}},L_S\Cat_\omega^{\mathrm{inc}})$ as established above, the equivalence $F\circ L_S\circ j\simeq\id_{L_S\Cat_\omega^{\mathrm{inc}}}\circ L_S\circ j$ lifts to $F\simeq\id_{L_S\Cat_\omega^{\mathrm{inc}}}$, so $\id$ underlies a monoidal equivalence (\cite[{dual of Proposition~5.1.7.15, \href{https://kerodon.net/tag/028B}{Tag\nobreakspace 028B}}]{Lur18}).
\end{proof}

\section{Simplicial homotopy theory}\label{sec:anchor-simplicial}

Simplicial realization and homotopy limits supply the resolution calculations for pasting families.
The escape-family clamping argument uses the Moore criterion.

\begin{proposition}[{Simplicial groups are Kan complexes \cite[{I, Lemma~3.4, p.~12}]{GJ09}}]
\label{src:escfam-moore-kan}
The underlying simplicial set of every simplicial group is a Kan complex.
\end{proposition}

\begin{proposition}[{Sequential colimits along monomorphisms (\cite[{II, Corollary~8.26, p.~137}]{GJ09})}]
\label{src:ggray-sequential-union}
Let $X_0\xrightarrow{f_0}X_1\xrightarrow{f_1}\cdots$ and $Y_0\xrightarrow{g_0}Y_1\xrightarrow{g_1}\cdots$ be $\omega$-sequences in $\sSet$ whose transition maps $f_j\colon X_j\mono X_{j+1}$ and $g_j\colon Y_j\mono Y_{j+1}$ are monomorphisms for all $j\geq0$.
\begin{enumerate}[label=\textup{(\roman*)}]
  \item\ilb{item:ggray-sequential-union-termwise}
    If $(h_j\colon X_j\to Y_j)_{j\geq0}$ is a morphism of $\omega$-sequences such that $h_j$ is a weak equivalence in $\sSet$ for every $j\geq0$, then the induced map $\colim_j h_j\colon\colim_j X_j\to\colim_j Y_j$ is a weak equivalence.
  \item\ilb{item:ggray-sequential-union-bonding}
    If every transition map $f_j\colon X_j\mono X_{j+1}$ is a weak equivalence, then for every $j_0\geq0$ the canonical map $X_{j_0}\to\colim_j X_j$ is a weak equivalence.
\end{enumerate}
\end{proposition}
\begin{proof}[prf:ggray-sequential-union-sset]
\emph{Assertion~\lk{section*.3114}{\textup{{\textup  {(i)}}\null }}.}
In the simplicial model category $\sSet$ with the Kan--Quillen model structure, every object is cofibrant, cofibrations are monomorphisms, and all filtered colimits exist.
Because $\omega$ contains no nonzero limit ordinals, an $\omega$-sequence in $\sSet$ whose transition maps are monomorphisms is a cofibrant $\omega$-sequence in the sense of \cite[{II, p.~135}]{GJ09}.
Hence \cite[{II, Corollary~8.26, p.~137}]{GJ09} implies that $\colim_j h_j\colon\colim_j X_j\to\colim_j Y_j$ is a weak equivalence.

\emph{Assertion~\lk{section*.3115}{\textup{{\textup  {(ii)}}\null }}.}
Fix $j_0\geq0$, and suppose that every transition map $f_j\colon X_j\mono X_{j+1}$ is a weak equivalence.
Consider the constant $\omega$-sequence $C_n:=X_{j_0}$ with transition maps $\id_{X_{j_0}}$ and the tail $\omega$-sequence $T_n:=X_{j_0+n}$ with transition maps $f_{j_0+n}$ for $n\geq0$.
Both are $\omega$-sequences of monomorphisms in $\sSet$.
The maps $h_0:=\id_{X_{j_0}}$ and $h_n:=f_{j_0+n-1}\circ\cdots\circ f_{j_0}\colon C_n\to T_n$ for $n\geq1$ assemble into a morphism of $\omega$-sequences in which each $h_n$ is a weak equivalence.
By assertion~\lk{section*.3114}{\textup{{\textup  {(i)}}\null }}, the induced map $\colim_n h_n\colon X_{j_0}\cong\colim_n C_n\to\colim_n T_n$ is a weak equivalence.
Because the shift inclusion $n\mapsto j_0+n$ of ordinals is cofinal, the canonical map $\colim_n T_n\to\colim_j X_j$ is an isomorphism identifying $\colim_n h_n$ with the canonical map $X_{j_0}\to\colim_j X_j$, which is therefore a weak equivalence.
\end{proof}

\begin{proposition}[{Bousfield--Kan homotopy colimits (\cite[{IV, Example~1.8, (1.9), p.~199}]{GJ09})}]
\label{src:ggray-hocolim}
For a small category $I$ and a covariant functor $X\colon I\to\sSet$, the Bousfield--Kan homotopy colimit $\operatorname{hocolim}_I X$ is the diagonal of the bisimplicial set whose $(q,m)$-simplices are pairs consisting of a chain $i_0\to\cdots\to i_q$ in $I$ and an element of $X(i_0)_m$ (\cite[{IV, Example~1.8, (1.9), p.~199}]{GJ09}).
Equivalently, it is the diagonal of $m\mapsto N(\int_I X_m)$, the nerves of the categories of elements of $X_m\colon I\to\mathsf{Set}$.
\end{proposition}

\begin{proposition}[{Homotopy colimits of equivalence-valued diagrams over weakly contractible indices (\cite[{IV, Lemma~5.7, pp.~237--239}]{GJ09})}]
\label{src:ggray-hocolim-fibres}
Let $I$ be a small category, let $X\colon I\to\sSet$ be a functor such that $X(\alpha)$ is a weak equivalence for every morphism $\alpha$ of $I$, and assume that $NI$ is weakly contractible.
Then for every object $i\in I$, the canonical map $X(i)\to\operatorname{hocolim}_I X$ (\lk{proposition.A.9.3}{Proposition\nobreakspace A.9.3\null }) is a weak equivalence (\cite[{IV, Lemma~5.7, (5.8)--(5.10), pp.~237--239}]{GJ09}).
\end{proposition}
\begin{proof}[prf:ggray-hocolim-fibres]
Fix $i\in I$, and factor the canonical projection $\pi\colon\operatorname{hocolim}_I X\to NI$ as a weak equivalence $w\colon\operatorname{hocolim}_I X\xrightarrow{\sim}E$ followed by a Kan fibration $p\colon E\to NI$.
By \cite[{IV, Lemma~5.7, (5.8)--(5.10), pp.~237--239}]{GJ09}, the pullback square on $X(i)\to\operatorname{hocolim}_I X$ over $i\colon\ast\to NI$ is homotopy cartesian in the proper model category $\sSet$ (\cite[{II, Corollary~8.6, p.~126}]{GJ09}), so the induced map $X(i)\to\ast\times_{NI}E$ is a weak equivalence (\cite[{II, Remark~8.17, p.~131}]{GJ09}).
Since $NI$ is weakly contractible, $i\colon\ast\to NI$ is a weak equivalence by two-out-of-three with $NI\to\ast$, so pulling back along the Kan fibration $p$ yields a weak equivalence $\ast\times_{NI}E\xrightarrow{\sim}E$ (\cite[{II, Corollary~8.13, p.~129}]{GJ09}).
Hence the composite $X(i)\to\ast\times_{NI}E\to E$ is a weak equivalence, and two-out-of-three with $w$ shows that $X(i)\to\operatorname{hocolim}_I X$ is a weak equivalence.
\end{proof}

\begin{proposition}[{Acyclic Serre microfibrations (\cite[{Lemma~2.2, p.~191}]{Wei05}, \cite[{Theorem~1.3 and \S2, pp.~650--653}]{Rap17})}]
\label{src:ehres-microfibration-acyclic}
Every Serre microfibration (\lk{definition.14.1.1}{Definition\nobreakspace 14.1.1\null }) whose fibres are nonempty and weakly contractible is both a Serre fibration and a weak homotopy equivalence \cite[{Lemma~2.2, p.~191}]{Wei05}, \cite[{Theorem~1.3 and \S2, pp.~650--653}]{Rap17}.
\end{proposition}

\begin{proposition}[{Open sub-semisimplicial microfibrations (\cite[{Proposition~2.8}]{GRW17})}]
\label{src:ehres-open-semisimplicial-microfibration}
Let $Y_\bullet$ be a semisimplicial set whose closed simplices embed into $\abs{Y_\bullet}$ (in particular, the nondegenerate nerve of every poset), let $Z$ be a Hausdorff space, and let $X_\bullet\subseteq Y_\bullet\times Z$ be a sub-semisimplicial space open in each degree.
Then the projection $\pi\colon\abs{X_\bullet}\to Z$ is a Serre microfibration (\lk{definition.14.1.1}{Definition\nobreakspace 14.1.1\null }) \cite[{Proposition~2.8}]{GRW17}.
\end{proposition}

\begin{proposition}[{Fibres of open sub-semisimplicial projections (\cite[{proof of Corollary~2.9}]{GRW17})}]
\label{src:ehres-open-semisimplicial-fibres}
For $Y_\bullet$, $Z$, and $X_\bullet\subseteq Y_\bullet\times Z$ as in \lk{proposition.A.9.6}{Proposition\nobreakspace A.9.6\null }, the strict fibre $\pi^{-1}(z)$ over every $z\in Z$ is homeomorphic to $\abs{X_\bullet(z)}$, where $X_\bullet(z)\times\{z\}=X_\bullet\cap(Y_\bullet\times\{z\})$ \cite[{proof of Corollary~2.9}]{GRW17}.
\end{proposition}

\begin{proposition}[{Realization adjunction and finite limits (\cite[{I, Propositions~2.2 and~2.4, pp.~7--9}]{GJ09})}]
\label{src:ehres-realization}
Geometric realization $\abs{-}\colon\sSet\to\Top_{\cg}$ is left adjoint to $\Sing$, takes values in compactly generated Hausdorff spaces, and preserves finite limits \cite[{I, Propositions~2.2 and~2.4, pp.~7--9}]{GJ09}.
\end{proposition}

\begin{proposition}[{Realization--singular Quillen equivalence (\cite[{I, \S3, p.~11, and \S11, pp.~60--64}]{GJ09})}]
\label{src:ehres-realization-equivalence}
The functor $\Sing$ sends Serre fibrations to Kan fibrations and weak homotopy equivalences to weak equivalences.
A map of simplicial sets is a weak equivalence if and only if its realization is a weak homotopy equivalence \cite[{I, after Proposition~11.1, p.~60}]{GJ09}.
For every simplicial set $W$ and every space $Y$, the unit $W\to\Sing\abs{W}$ and the counit $\abs{\Sing Y}\to Y$ are weak equivalences \cite[{I, \S3, p.~11, and \S11, pp.~60--64, especially Theorem~11.4 and its proof}]{GJ09}.
\end{proposition}

\begin{proposition}[{Trivial Kan fibrations and boundary lifting (\cite[{I, Theorem~11.2, p.~61}]{GJ09})}]
\label{src:ehres-kan-fibrations}
A map between arbitrary simplicial sets is a trivial Kan fibration if and only if, for every $n\geq0$, it has the right lifting property against $\partial\Delta^n\to\Delta^n$; in particular, trivial Kan fibrations are stable under pullback \cite[{I, Theorem~11.2, p.~61}]{GJ09}.
\end{proposition}

\begin{proposition}[{Proper simplicial model structure on $\sSet$ (\cite[{II, Corollary~8.6, p.~126}]{GJ09})}]
\label{src:ehres-sset-proper-model}
Simplicial sets, endowed with the Kan model structure, form a proper simplicial model category \cite[{II, Corollary~8.6, p.~126}]{GJ09}.
\end{proposition}

\begin{proposition}[{Simplicial homotopy groups of Kan complexes (\cite[{I, \S7, pp.~25--32}]{GJ09}, \cite[{I, \S11, p.~60}]{GJ09})}]
\label{src:ehres-kan-homotopy-groups}
Let $A$ be a Kan complex, let $v\in A_0$, and let $d\geq1$.
Write $v$ also for the constant simplices at $v$.
\begin{enumerate}[label=\textup{(\roman*)}]
  \item\ilb{item:ehres-kan-homotopy-groups-representatives}
    Realization induces a bijection $\pi_0(A)\to\pi_0(\abs A)$ and isomorphisms $\pi_d(A,v)\to\pi_d(\abs A,v)$ \cite[{I, Proposition~11.1 and the following paragraph, p.~60}]{GJ09}.
    Hence every class in $\pi_d(\abs A,v)$ is represented by a simplex $\Delta^d\to A$ whose boundary is constant at $v$.
  \item\ilb{item:ehres-kan-homotopy-groups-trivial}
    A simplex $\alpha\colon\Delta^d\to A$ whose boundary is constant at $v$ represents the trivial class if and only if there is a simplex $\omega\in A_{d+1}$ with $d_{d+1}\omega=\alpha$ and $d_i\omega=v$ for $0\leq i\leq d$ \cite[{I, Lemma~7.4, p.~28}]{GJ09}.
  \item\ilb{item:ehres-kan-homotopy-groups-detection}
    A map $f\colon A\to B$ of Kan complexes is a weak equivalence if and only if $\pi_0(f)$ is bijective and $f_*\colon\pi_d(A,v)\to\pi_d(B,f(v))$ is an isomorphism for all $v\in A_0$ and $d\geq1$ \cite[{I, (7.9), p.~32}]{GJ09}.
\end{enumerate}
\end{proposition}

\begin{proposition}[{The Kan replacement $\Ex^\infty$ (\cite[{III, Theorem~4.8, p.~188}]{GJ09})}]
\label{src:ehres-ex-infinity}
The subdivision--extension adjunction $\Sd\dashv\Ex$ yields the natural Kan replacement $\Ex^\infty=\colim_r\Ex^r$, whose canonical map $X\to\Ex^\infty X$ is a weak equivalence into a Kan complex for every simplicial set $X$ \cite[{III, \S4 and Theorem~4.8, pp.~183--188}]{GJ09}.
\end{proposition}

\begin{proposition}[{Diagonals of bisimplicial sets (\cite[{IV, Proposition~1.7, p.~199}]{GJ09})}]
\label{src:ehres-diagonal}
Every pointwise weak equivalence of bisimplicial sets induces a weak equivalence on diagonal simplicial sets \cite[{IV, Proposition~1.7, p.~199}]{GJ09}.
\end{proposition}

\begin{proposition}[{Injective fibrancy on inverse categories (\cite[{Corollary~A.2.9.24}]{Lur09})}]
\label{src:ehres-injective-matching}
If $\ob(\mathcal I^{\op})$ admits a well-ordering $\leq$ such that $\Hom_{\mathcal I^{\op}}(x,y)=\varnothing$ for $x>y$ and $\Hom_{\mathcal I^{\op}}(x,x)=\{\id_x\}$, then a diagram $X\colon\mathcal I\to\sSet$ is injectively fibrant if and only if for every $i\in\ob\mathcal I$ the matching map $X_i\to M_i X=\lim_{(i\to j)\neq\id_i}X_j$ \cite[{Notation~A.2.9.7}]{Lur09} is a Kan fibration \cite[{Corollary~A.2.9.24}]{Lur09}.
\end{proposition}

\begin{proposition}[{Homotopy limits of injectively fibrant diagrams (\cite[{Proposition~A.3.3.12 and Remark~A.3.3.13}]{Lur09})}]
\label{src:ehres-injective-limits}
For an injectively fibrant diagram $X\colon\mathcal I\to\sSet$ of Kan complexes, the strict limit cone exhibits $\lim_{\mathcal I}X$ as the homotopy limit of $X$ in $\sSet$ and in the fibrant simplicial category $\sSet^\circ$ of Kan complexes \cite[{Proposition~A.3.3.12}]{Lur09}, \cite[{Remark~A.3.3.13}]{Lur09}.
\end{proposition}

\begin{proposition}[{Homotopy limits in $\sSet^\circ$ are limits in $\Spa$ (\cite[{Theorem~4.2.4.1}]{Lur09})}]
\label{src:ehres-homotopy-limits-spaces}
Let $\sSet^\circ$ be the fibrant simplicial category of Kan complexes, let $\mathcal I$ be a small fibrant simplicial category, and let $X\colon\mathcal I\to\sSet^\circ$ be a simplicial functor.
Every compatible family $L\to X(i)$ that exhibits $L$ as a homotopy limit of $X$ induces a limit cone on $N_\Delta X$ in $\Spa=N_\Delta(\sSet^\circ)$, by the opposite of \cite[{Theorem~4.2.4.1}]{Lur09}.
\end{proposition}

\begin{proposition}[{The canonical map $X\to\Ex X$ is a weak equivalence (\cite[{III, Theorem~4.6, p.~186}]{GJ09})}]
\label{src:ehres-ex-weak-equivalence}
For every simplicial set $X$ and every $r\geq0$, the canonical map $\eta^r_X\colon X\to\Ex^r X$ is a weak equivalence \cite[{III, Theorem~4.6, p.~186}]{GJ09}.
\end{proposition}

\begin{proposition}[Homotopy cartesian square criterion]
\label{src:ehres-gj09-homotopy-cartesian}
Let $P\to Y\to Z$ and $P\to X\to Z$ form a commutative square in a proper model category.
The square is homotopy cartesian if and only if there is a factorization $Y\xrightarrow{\sim}\widetilde{Y}\to Z$ with the first map a weak equivalence and the second a fibration such that the induced map $P\to X\times_Z\widetilde{Y}$ is a weak equivalence \cite[{II, Remark~8.17, p.~131}]{GJ09}.
\end{proposition}

\section{CW complexes and fibrations}\label{sec:anchor-cw}

The geometric Gray product uses CW filtrations and comparison of basepoints.
The strata calculations use the homotopy sequence of a fibration.

\begin{proposition}[{Basepoint change along free homotopies (\cite[{Theorem~VII.7.2(a)--(b), p.~459}]{Bre93})}]
\label{src:ggray-free-homotopy-basepoint}
Let $X$ be a topological space, let $i\geq1$, and let $\omega\colon[0,1]\to X$ be a path from $x_0=\omega(0)$ to $x_1=\omega(1)$.
There is a group isomorphism $\omega_\#\colon\pi_i(X,x_1)\xrightarrow{\cong}\pi_i(X,x_0)$ such that:
\begin{enumerate}[label=\textup{(\roman*)}]
  \item\ilb{item:ggray-free-homotopy-basepoint-formula} if $H\colon S^i\times[0,1]\to X$ is a free homotopy from $\alpha=H(-,0)$ to $\beta=H(-,1)$ with basepoint track $H(s_0,-)=\omega$, then $[\alpha]=\omega_\#[\beta]$ in $\pi_i(X,x_0)$;
  \item\ilb{item:ggray-free-homotopy-basepoint-rel} if $\omega'$ is homotopic to $\omega$ relative to $\{0,1\}$, then $\omega'_\#=\omega_\#$ (\cite[{Theorem~VII.7.2(a)--(b), p.~459}]{Bre93}).
\end{enumerate}
\end{proposition}

\begin{proposition}[{Bundle projections are Serre fibrations, \cite[{Definition~II.13.1, p.~106 and Corollary~VII.6.12, p.~455}]{Bre93}}]
\label{src:cdict-bundle-fibration}
Let $p\colon X\to B$ be a continuous map between Hausdorff spaces, and let $F$ be a Hausdorff space.
Suppose that every point of $B$ has an open neighbourhood $U$ admitting a homeomorphism $\varphi\colon U\times F\xrightarrow{\cong}p^{-1}(U)$ with $p(\varphi(b,y))=b$ for all $(b,y)\in U\times F$.
Then $p$ is a Serre fibration.
\end{proposition}

\begin{proposition}[{Homotopy exact sequence of a Serre fibration, \cite[{Theorem~VII.6.7, p.~453}]{Bre93}}]
\label{src:cdict-fibration-homotopy-sequence}
Let $p\colon Y\to B$ be a Serre fibration, let $y_0\in Y$, set $b_0=p(y_0)$, and put $F=p^{-1}(b_0)$.
Then there is a long exact sequence of homotopy groups
\[
  \cdots\longrightarrow\pi_r(F,y_0)\longrightarrow\pi_r(Y,y_0)\xrightarrow{\;p_*\;}\pi_r(B,b_0)\longrightarrow\pi_{r-1}(F,y_0)\longrightarrow\cdots.
\]
\end{proposition}

\begin{proposition}[{Cellular homology of a CW complex, \cite[{Theorem~IV.10.3, p.~204}]{Bre93}}]
\label{src:cdict-cw-homology-vanishing}
For every CW complex $K$, the singular homology $H_*(K;\Z)$ is isomorphic to the homology of its cellular chain complex $C_*(K)$.
In particular, if $K$ is an $N$-dimensional CW complex ($N\geq0$), then $H_r(K;\Z)=0$ for every $r>N$.
\end{proposition}

\begin{proposition}[{Products of CW complexes, \cite[{\S IV.12 and Theorem~IV.12.3}]{Bre93}}]
\label{src:cpd-bredon-cw-product}
Let $K$ and $L$ be CW complexes with $L$ locally finite.
The product $K\times L$ has a CW structure with cells $e^i\times e^j$ of dimension $i+j$, and its weak topology is the product topology \cite[{\S IV.12 and Theorem~IV.12.3}]{Bre93}.
\end{proposition}

\begin{proposition}[{Euler--Poincar\'e, \cite[{Definition~IV.13.2 and Theorem~IV.13.3}]{Bre93}}]
\label{src:cpd-bredon-euler-poincare}
If $K$ is a finite CW complex with $a_j$ cells in degree $j$, then
\[
  \sum_{j\geq0}(-1)^j\operatorname{rank}H_j(K;\Z)=\sum_{j\geq0}(-1)^j a_j
\]
\cite[{Definition~IV.13.2 and Theorem~IV.13.3}]{Bre93}.
\end{proposition}

\begin{proposition}[{Homological Whitehead theorem (\cite[{Corollary~4.33, p.~367}]{Hat02})}]
\label{src:unival-hatcher-homology-whitehead}
A map \(f\colon X\to Y\) of simply connected CW complexes is a homotopy equivalence if it induces an isomorphism on integral homology in every degree (\cite[{Corollary~4.33, p.~367}]{Hat02}).
\end{proposition}

\section{Piecewise-linear topology}\label{sec:anchor-pl}

The conical calculus uses subdivision and links.
The radial classification and collar comparison adapt the Alexander trick and collar uniqueness, respectively.
Page numbers for \cite{Fri20} are those of the author manuscript of 24 July 2019.

\begin{proposition}[{Intersections, products, and locally finite unions of polyhedra (\cite[{Examples~1.3(3)--(5), p.~4}]{RS72})}]
\label{src:conpl-polyhedral-operations}
Finite intersections and finite products of Euclidean polyhedra, and locally finite unions of compact Euclidean polyhedra, are polyhedra \cite[{Examples~1.3(3)--(5), p.~4}]{RS72}.
\end{proposition}

\begin{proposition}[{Restrictions and locally finite compact gluings of PL maps (\cite[{Definition~1.4 and Examples~1.5(1)--(4), p.~5}]{RS72})}]
\label{src:conpl-finite-pl-calculus}
Linear maps between Euclidean polyhedra and restrictions of PL maps to subpolyhedra are PL; a map defined on a locally finite union of compact subpolyhedra whose restriction to each piece is PL is itself PL (in particular, PL regularity is local on compact subpolyhedral neighbourhoods) \cite[{Definition~1.4 and Examples~1.5(1)--(4), p.~5}]{RS72}.
\end{proposition}

\begin{proposition}[{Cones of PL maps (\cite[{Exercise~1.6(3), pp.~5--6}]{RS72})}]
\label{src:conpl-pl-cones}
The cone on a PL map (respectively, PL homeomorphism) between compact Euclidean polyhedra is a PL map (respectively, PL homeomorphism) \cite[{Exercise~1.6(3), pp.~5--6}]{RS72}.
\end{proposition}

\begin{proposition}[{Images of compact polyhedra (\cite[{Corollary~2.5, p.~13}]{RS72})}]
\label{src:conpl-compact-images}
The image of a compact polyhedron under a PL map is a compact polyhedron \cite[{Corollary~2.5, p.~13}]{RS72}.
\end{proposition}

\begin{proposition}[{Cuts and products of convex cells (\cite[{Examples~2.6(1), (3)--(5), p.~13}]{RS72})}]
\label{src:conpl-convex-cell-cuts}
The convex hull of a nonempty finite set of points of a Euclidean space is a compact convex polyhedral cell.
Every nonempty finite intersection or product of compact convex polyhedral cells, and every nonempty intersection of a compact convex polyhedral cell with an affine subspace or a closed half-space, is a compact convex polyhedral cell \cite[{Examples~2.6(1), (3)--(5), p.~13}]{RS72}.
\end{proposition}

\begin{proposition}[{Barycentric refinement of covers (\cite[{\S2, pp.~3--4}]{Bry01})}]
\label{src:conpl-barycentric-covers}
Let $K$ be a finite simplicial complex and let $\mathcal U$ be a finite open cover of $\abs{K}$.
There exists $m\geq0$ such that every closed vertex star (and in particular every closed simplex) of $\abs{\sd^m K}$ lies in some $U\in\mathcal U$ \cite[{\S2, pp.~3--4}]{Bry01}.
\end{proposition}

\begin{proposition}[{Simplicial subdivision of cell complexes (\cite[{Proposition~2.9, p.~16}]{RS72})}]
\label{src:conpl-cell-subdivision}
Every finite complex of compact convex polyhedral cells subdivides into a simplicial complex without adding vertices \cite[{Proposition~2.9, p.~16}]{RS72}.
\end{proposition}

\begin{proposition}[{Triangulation compatible with compact subpolyhedra (\cite[{Theorem~2.11 and Addendum~2.12, p.~16}]{RS72})}]
\label{src:conpl-pl-foundations}
Every compact polyhedron admits a finite triangulation containing finitely many given compact subpolyhedra as subcomplexes; moreover, every given finite triangulation admits a finite subdivision with this property \cite[{Theorem~2.11 and Addendum~2.12, p.~16}]{RS72}.
\end{proposition}

\begin{proposition}[{Simplicial subdivision of a PL map (\cite[{Theorem~2.14, p.~17}]{RS72})}]
\label{src:conpl-simplicial-subdivision}
For every PL map between compact polyhedra with given finite triangulations, there are finite subdivisions of both triangulations for which the map is simplicial \cite[{Theorem~2.14, p.~17}]{RS72}.
\end{proposition}

\begin{proposition}[{Simultaneous subdivision of finite one-way trees (\cite[{Theorem~2.15, p.~18}]{RS72})}]
\label{src:conpl-one-way-tree-subdivision}
A \emph{finite one-way tree} of finitely triangulated compact polyhedra and PL maps is a diagram indexed by a finite directed tree in which every vertex is the domain of at most one edge \cite[{p.~18}]{RS72}.
Every finite one-way tree of finitely triangulated compact polyhedra and PL maps admits simultaneous finite simplicial subdivisions refining the given triangulations and making all maps simplicial \cite[{Theorem~2.15, p.~18}]{RS72}.
\end{proposition}

\begin{proposition}[{Extension of subdivisions (\cite[{Lemma~2.17, p.~19}]{RS72})}]
\label{src:conpl-subdivision-extension}
Every subdivision of a subcomplex of a finite simplicial complex extends to a subdivision of the ambient complex \cite[{Lemma~2.17, p.~19}]{RS72}.
\end{proposition}

\begin{proposition}[{Barycentric derived subdivisions (\cite[{Lemma~2.17, Derived Subdivisions and Exercise~(1), pp.~19--20}]{RS72})}]
\label{src:conpl-barycentric-derived}
For a finite simplicial complex $K$ in $\R^n$, the simplices spanned by the barycentres $\hat A_0,\ldots,\hat A_r$ of the chains $A_0<\cdots<A_r$ of simplices of $K$ form a simplicial subdivision $K^{(1)}$ of $K$, the barycentric first derived \cite[{Lemma~2.17, Derived Subdivisions and Exercise~(1), pp.~19--20}]{RS72}.
\end{proposition}

\begin{proposition}[{Locally finite cell subdivisions (\cite[{\S2, Subdivisions, p.~3}]{Bry01})}]
\label{src:lf-pl-structures}
On a locally finite geometric simplicial complex, the pairwise intersections of two locally finite subdivisions form a locally finite complex of compact convex cells.
Choose a total order on the vertices of a locally finite complex of compact convex cells, and cone each cell inductively from its least vertex over the subdivided boundary faces that do not contain this vertex.
The result is a locally finite simplicial subdivision without new vertices.
It depends on each cell only through its induced vertex order, and it leaves simplices unsubdivided.
Every locally finite subdivision of a subcomplex extends to a locally finite subdivision of the ambient complex \cite[{\S2, Subdivisions, p.~3}]{Bry01}.
\end{proposition}

\begin{proposition}[{Point links in PL manifolds (\cite[{Exercise~2.21(1)--(2), p.~22}]{RS72})}]
\label{src:conpl-point-links}
In a PL $d$-manifold with boundary (\lk{convention.11.1.34}{Convention\nobreakspace 11.1.34\null }), the point link (\lk{definition.11.1.35}{Definition\nobreakspace 11.1.35\null }) is a PL $(d-1)$-sphere at interior points and a PL $(d-1)$-ball at boundary points; in particular, PL homeomorphisms of PL manifolds preserve boundaries \cite[{Exercise~2.21(1)--(2), p.~22}]{RS72}.
\end{proposition}

\begin{proposition}[{PL balls are manifolds with boundary (\cite[{Example~1.9(4), p.~8}]{RS72})}]
\label{src:conpl-ball-manifold}
For every $d\geq0$, every PL $d$-ball (\lk{convention.11.1.34}{Convention\nobreakspace 11.1.34\null }) is a PL $d$-manifold with boundary.
Indeed, the simplex $\Delta^d$ is a linear $d$-cell and hence PL isomorphic to the cube $[0,1]^d$ \cite[{Corollary~2.20, p.~21}]{RS72}, which is a PL $d$-manifold with boundary \cite[{Example~1.9(4), p.~8}]{RS72}.
\end{proposition}

\begin{proposition}[{Linear cells are PL balls with matching boundary (\cite[{Corollary~2.20 and Remark following Exercise~2.21, pp.~21--22}]{RS72})}]
\label{src:conpl-convex-balls}
Every linear $d$-cell (\lk{definition.11.1.36}{Definition\nobreakspace 11.1.36\null }) is a PL $d$-ball (\lk{convention.11.1.34}{Convention\nobreakspace 11.1.34\null }), hence a PL $d$-manifold with boundary (\lk{proposition.A.11.15}{Proposition\nobreakspace A.11.15\null }) whose cell interior and frontier coincide with its manifold interior and boundary \cite[{Corollary~2.20, p.~21}]{RS72}, \cite[{Remark following Exercise~2.21, p.~22}]{RS72}.
\end{proposition}

\begin{proposition}[{Collapses are deformation retractions (\cite[{\S3, p.~39}]{RS72})}]
\label{src:conpl-collapse-retraction}
Let $X=X_0\supseteq X_1\supseteq\cdots\supseteq X_m=Y$ be a finite collapse of polyhedra.
Thus for $1\leq i\leq m$, $X_{i-1}=X_i\cup B_i$ for a PL ball $B_i$ of some dimension $n_i\geq1$, and $F_i=X_i\cap B_i$ is a closed subpolyhedron of $\partial B_i$ that is a PL $(n_i-1)$-ball \cite[{\S3, p.~39}]{RS72}.
If $Y$ is closed in $X$, then there is a PL strong deformation retraction of $X$ onto $Y$.
\end{proposition}
\begin{proof}[prf:conpl-collapse-retraction]
By concatenation, it suffices to retract $X_{i-1}$ onto $X_i$.
Since balls are compact, $X_i=Y\cup B_{i+1}\cup\cdots\cup B_m$ is closed in $X$.
Put $D=\Delta^{n_i-1}$.
The prism $D\times[0,1]$ is a PL ball (\lk{proposition.A.11.16}{Proposition\nobreakspace A.11.16\null }).
Hence a PL isomorphism $F_i\cong D\times\{0\}$ extends to a PL isomorphism $\phi\colon B_i\to D\times[0,1]$ \cite[{Corollary~3.15, p.~36}]{RS72}.
Define $h\colon X_{i-1}\times[0,1]\to X_{i-1}$ by
\[
  h(x,s)=
  \begin{cases}
    x & \text{if }x\in X_i,\\
    \phi^{-1}\bigl(z,\max\{u-s,0\}\bigr) & \text{if }x\in B_i\text{ and }\phi(x)=(z,u).
  \end{cases}
\]
The two formulas agree on $F_i$, where $u=0$.
Each of them is PL on a closed subpolyhedron, so $h$ is PL (\lk{section*.1266}{Lemma\nobreakspace 11.1.38\null \nobreakspace\textup{{\textup  {(ii)}}\null }}).
It starts at the identity, fixes $X_i$, and ends in $X_i$.
\end{proof}

\begin{proposition}[Triangulations of open PL subspaces]
\label{src:conpl-fri20-open-subspace}
An open subset $U$ of a PL space $X$ inherits a PL structure from the coordinate maps whose images lie in $U$. Given a triangulation $t\colon\abs{K}\xrightarrow{\cong}X$, there is a triangulation $u\colon\abs{J}\xrightarrow{\cong}U$ such that $t^{-1}u$ embeds each simplex of $J$ affinely into some simplex of $K$ \cite[{Example~B.4.2, p.~732}]{Fri20}, \cite[{Example~2.5.10, p.~41}]{Fri20}.
\end{proposition}

\begin{proposition}[Subdivision of PL maps of complexes]
\label{src:conpl-fri20-proper-pl-map}
Let $K$ and $L$ be locally finite simplicial complexes in $\R^\infty$ \cite[{Definition~B.1.5, p.~719}]{Fri20}, and let $f\colon\abs{K}\to\abs{L}$ map every finite subcomplex of $K$ into a finite subcomplex of $L$ by a PL map of Euclidean polyhedra, that is, a continuous map whose graph is a finite union of compact convex cells \cite[{Definition~B.1.24, p.~722}]{Fri20}, \cite[{Definition~B.2.15, p.~726}]{Fri20}.
Then $K$ has a subdivision on each simplex of which $f$ is linear into a simplex of $L$.
If $f$ is proper, then there are subdivisions $K'$ of $K$ and $L'$ of $L$ such that $f$ sends vertices of $K'$ to vertices of $L'$ and maps each simplex of $K'$ affinely into a simplex of $L'$ \cite[{Theorem~B.2.19, p.~727}]{Fri20}.
\end{proposition}

\begin{proposition}[Composites of PL maps of Euclidean polyhedra]
\label{src:conpl-fri20-euclidean-composition}
The composite of two PL maps of Euclidean polyhedra (in the sense of \lk{proposition.A.11.19}{Proposition\nobreakspace A.11.19\null }) is PL \cite[{Example~B.1.27, p.~722}]{Fri20}.
\end{proposition}

\section{Stratified spaces and exit paths}\label{sec:anchor-exit}

Exodromy and stratified van Kampen supply the exit-nerve comparison.
The construction of exit sections adapts the exit-path fibration.

\begin{theorem}[{Exit-path $\infty$-categories of conically stratified spaces (\cite[{Theorem~A.6.4, p.~1428}]{Lur17})}]
\label{src:exit-ha-exit-paths}
Let $X$ be a conically $A$-stratified topological space over a poset $A$, with exit simplices $\Sing^A(X)$ (\lk{definition.20.3.1}{Definition\nobreakspace 20.3.1\null }).
By \cite[{Theorem~A.6.4, p.~1428}]{Lur17}, $\Sing^A(X)$ is an $\infty$-category, and an edge $e\in\Sing^A(X)_1$ is an equivalence in $\Sing^A(X)$ if and only if its image lies in a single stratum of $X$.
\end{theorem}

\begin{theorem}[{Exit-path descent along open covers (\cite[{Theorem~A.7.1, p.~1436}]{Lur17})}]
\label{src:exit-ha-svk}
Let $X$ be a conically $A$-stratified topological space over a poset $A$, let $\mathcal I$ be a small ordinary category, and let $U\colon\mathcal I\to\Open(X)$ be a functor such that, for every $x\in X$, the nerve $N(\mathcal I_x)$ of the full subcategory $\mathcal I_x=\{i\in\mathcal I:x\in U(i)\}$ is weakly contractible.
By \cite[{Theorem~A.7.1, p.~1436}]{Lur17}, the open inclusions induce an equivalence in $\CatInf$:
\[
  \colim_{i\in N(\mathcal I)}\Sing^A\bigl(U(i)\bigr)\xrightarrow{\;\simeq\;}\Sing^A(X).
\]
\end{theorem}

\begin{theorem}[{Exodromy for conically stratified spaces (\cite[{Theorem~A.9.3, p.~1457}]{Lur17})}]
\label{src:exit-ha-exodromy}
Let $X$ be a paracompact topological space locally of singular shape, let $A$ be a poset satisfying the ascending chain condition, and suppose that $X$ is conically $A$-stratified.
Let $\Shv_A^{\mathrm{cbl}}(X)$ be the $\infty$-category of $A$-constructible sheaves of spaces on $X$, those whose restriction to every stratum is locally constant.
The exodromy functor of \cite[{Construction~A.9.2 and Theorem~A.9.3, p.~1457}]{Lur17} is an equivalence
\[
  \operatorname{Exo}\colon\Fun\bigl(\Sing^A(X),\Spa\bigr)\xrightarrow{\;\simeq\;}\Shv_A^{\mathrm{cbl}}(X).
\]
\end{theorem}
\begin{proof}[prf:exit-ha-exodromy]
For every open $F_\sigma$ subset $U\subseteq X$, write $\mathcal D(U):=\Fun(\Sing^A(U),\Spa)$ and $\mathcal C(U):=\Shv_A^{\mathrm{cbl}}(U)$.
Every open $F_\sigma$ subset $U\subseteq X$ inherits paracompactness, local singular shape, and a conical $A$-stratification from $X$, so the exodromy functor of \cite[{Construction~A.9.2, p.~1457}]{Lur17} restricts to a functor $\Psi_U\colon\mathcal D(U)\to\mathcal C(U)$ by \cite[{Lemma~A.9.5, p.~1458}]{Lur17} and \cite[{Lemma~A.9.10, p.~1459}]{Lur17}.

\emph{Step~1: it suffices to treat conical charts.}
Fix an open $F_\sigma$ subset $U\subseteq X$, and let $\mathcal S$ be the poset, ordered by inclusion, of open $F_\sigma$ subsets $V\subseteq U$ homeomorphic as $A$-stratified spaces to $Z\times C(Y)$, where $Z$ is the $a$-stratum of $V$ for some $a\in A$ and $Y$ is $A_{>a}$-stratified.
For every $x\in U$, put $\mathcal S_x:=\{V\in\mathcal S:x\in V\}$.
By \cite[{Lemma~A.5.16, p.~1425}]{Lur17}, $\mathcal S_x$ is nonempty, and for all $V_1,V_2\in\mathcal S_x$ the open $F_\sigma$ intersection $V_1\cap V_2$ contains some $V_3\in\mathcal S_x$.
Hence $\mathcal S_x^{\op}$ is filtered, so $N(\mathcal S_x)\cong N(\mathcal S_x^{\op})^{\op}$ is weakly contractible by \cite[{Proposition~9.1.1.17, \href{https://kerodon.net/tag/02PH}{Tag\nobreakspace 02PH}}]{Lur18}.
By \lk{theorem.A.12.2}{Theorem\nobreakspace A.12.2\null }, the open inclusions induce $\colim_{V\in N(\mathcal S)}\Sing^A(V)\xrightarrow{\simeq}\Sing^A(U)$ in $\CatInf$, and therefore restriction induces an equivalence $\mathcal D(U)\xrightarrow{\simeq}\lim_{V\in N(\mathcal S)^{\op}}\mathcal D(V)$.

For every open $F_\sigma$ subset $W\subseteq X$, let $\chi_W\in\Shv(X)$ be the sheaf with $\chi_W(W')=\ast$ if $W'\subseteq W$ and $\chi_W(W')=\varnothing$ otherwise.
For every $x\in U$, the stalk of $\colim_{V\in N(\mathcal S)}\chi_V$ at $x$ is equivalent to $\abs{N(\mathcal S_x)}\simeq\ast$, so the canonical map $\colim_{V\in N(\mathcal S)}\chi_V\to\chi_U$ is $\infty$-connective by \cite[{Lemma~A.3.9, p.~1416}]{Lur17} and therefore an equivalence in the hypercomplete $\infty$-topos $\Shv(X)^{\mathrm{hyp}}$.
Applying \cite[{Theorem~6.1.3.9}]{Lur09} to $\Shv(X)^{\mathrm{hyp}}$ gives an equivalence $\Shv(U)^{\mathrm{hyp}}\simeq\Shv(X)^{\mathrm{hyp}}_{/\chi_U}\xrightarrow{\simeq}\lim_{V\in N(\mathcal S)^{\op}}\Shv(V)^{\mathrm{hyp}}$.
By \cite[{Proposition~A.5.9, p.~1422}]{Lur17}, every $A$-constructible sheaf on $U$ or on $V\in\mathcal S$ is hypercomplete, and constructibility is local on the open cover $\mathcal S$, so restriction induces an equivalence $\mathcal C(U)\xrightarrow{\simeq}\lim_{V\in N(\mathcal S)^{\op}}\mathcal C(V)$.
Since $\Psi$ commutes with restriction to open $F_\sigma$ subsets by \cite[{Example~A.9.8, p.~1459}]{Lur17}, $\Psi_U$ is an equivalence whenever $\Psi_V$ is an equivalence for every $V\in\mathcal S$.

Because $A$ satisfies the ascending chain condition, we argue by well-founded induction on $a\in A$ with respect to the reverse order $>$.
Let $U=Z\times C(Y)\in\mathcal S$ have central label $a$.
If $Z=\varnothing$, then $U=\varnothing$, so $\mathcal D(U)\simeq\ast\simeq\mathcal C(U)$ and $\Psi_U$ is an equivalence.
Assume $Z\neq\varnothing$, let $i\colon Z\hookrightarrow U$ and $j\colon U':=U\setminus Z\hookrightarrow U$ be the inclusions, and let $\pi\colon U\to Z$ be the projection.
Since $U'=Z\times Y\times(0,\infty)=\bigcup_{m\geq1}Z\times Y\times[1/m,\infty)$ is an open $F_\sigma$ subset of $U$ whose strata all have labels strictly greater than $a$, every chart in $U'$ has central label greater than $a$.
By the induction hypothesis and the reduction above, $\Psi_{U'}$ is an equivalence.

\emph{Step~2: the functor $k\colon\Sing(Z)\to\Sing^A(U)$ induced by $i$ is left adjoint to the functor $r$ induced by $\pi$.}
We have $rk=\id_{\Sing(Z)}$.
Define $H\colon U\times[0,1]\to U$ by $H((z,(y,s)),t)=(z,(y,st))$ for $(y,s)\in Y\times(0,\infty)$ and $t>0$, and $H((z,c),t)=(z,\ast)$ whenever $t=0$ or $c=\ast$, where $\ast$ is the cone point of $C(Y)$.
Write $d_U\colon U\to A$ for the stratification map, so $d_U(H(u,t))=a$ when $t=0$ and $d_U(H(u,t))=d_U(u)$ when $t>0$.
Then $H$ is a continuous homotopy from $i\pi$ to $\id_U$: for every $m$-simplex $(\sigma,\tau)$ of $\Sing^A(U)\times\Delta^1$ where $\sigma$ has exit chain $a_0\leq\cdots\leq a_m$ and $\tau^{-1}(1)=\{\ell,\ldots,m\}$, we have $\abs{\tau}(u)=0$ if and only if $\max\{p:u_p>0\}<\ell$, hence $d_U(H(\sigma(u),\abs{\tau}(u)))=b_{\max\{p:u_p>0\}}$ for the chain $b_p=a$ ($p<\ell$) and $b_p=a_p$ ($p\geq\ell$).
Thus $H$ maps $\Sing^A(U)\times\Delta^1$ into $\Sing^A(U)$ (\lk{definition.20.3.1}{Definition\nobreakspace 20.3.1\null }), inducing a natural transformation $\eta\colon kr\to\id_{\Sing^A(U)}$ whose restriction along $k$ and whose image under $r$ are identities.
Hence $k\dashv r$.
Passing to $\Fun(-,\Spa)$ reverses $1$-morphisms while preserving the direction of natural transformations, so $r^*\colon\mathcal D(Z)\to\mathcal D(U)$ is fully faithful and left adjoint to $k^*$.

\emph{Step~3: $\mathcal D(U)$ and $\mathcal C(U)$ are glued from $U'$ and $Z$.}
We verify the dual of \cite[{Definition~A.8.1 and Remark~A.8.3, p.~1444}]{Lur17}.
Let $\mathcal D_0\hookrightarrow\mathcal D(U)$ be the full subcategory of functors with empty values on $Z$, and let $\mathcal D_1\hookrightarrow\mathcal D(U)$ be the essential image of $r^*$.
Since no exit path leads from $U'$ to $Z$, left Kan extension $j_!$ from $\Sing^A(U')$ is extension by $\varnothing$, and the inclusions of $\mathcal D_0$ and $\mathcal D_1$ admit the right adjoints $j_!j^*$ and $r^*k^*$.
Both right adjoints preserve finite colimits and jointly detect equivalences, and $r^*k^*$ carries $\mathcal D_0$ to the initial object.
Thus $\mathcal D(U)^{\op}$ is a recollement of $\mathcal D_0^{\op}$ and $\mathcal D_1^{\op}$.

Let $\mathcal C_0,\mathcal C_1\hookrightarrow\mathcal C(U)$ be the full subcategories spanned by the constructible sheaves in the essential images of $j_!$ and $\pi^*$.
By \cite[{Lemma~A.9.11, p.~1460}]{Lur17}, $\pi^*\colon\Shv(Z)\hookrightarrow\Shv(U)$ is fully faithful.
By \cite[{Proposition~A.5.9, p.~1422}]{Lur17}, \cite[{Lemma~A.9.13, p.~1461}]{Lur17}, and \cite[{Lemma~A.9.14, p.~1461}]{Lur17}, $\mathcal C(U)$ admits finite colimits computed in $\Shv(U)$, and the inclusions of $\mathcal C_0$ and $\mathcal C_1$ admit the complementary finite-colimit-preserving right adjoints $j_!j^*$ and $\pi^*i^*$, so $\mathcal C(U)^{\op}$ is a recollement of $\mathcal C_0^{\op}$ and $\mathcal C_1^{\op}$.

\emph{Step~4: $\Psi_U$ is an equivalence.}
We verify the hypotheses of the dual of \cite[{Proposition~A.8.14, p.~1450}]{Lur17}.
The functor $\Psi_U$ preserves finite colimits by \cite[{Lemma~A.9.15, p.~1461}]{Lur17}.
By \cite[{Remark~A.5.18, p.~1426}]{Lur17}, the full stratum $Z=U_a$ of $U$ is paracompact and locally of singular shape.
Hence \cite[{Example~A.9.8, p.~1459}]{Lur17} and \cite[{Lemma~A.9.9, p.~1459}]{Lur17} give equivalences
\begin{equation}\label{eq:exit-ha-exodromy-restrictions}
  j^*\Psi_U\simeq\Psi_{U'}j^*,
  \qquad
  i^*\Psi_U\simeq\Psi_Zk^*.
\end{equation}
\begin{enumerate}[label=\textup{(\alph*)}]
  \item For every $D\in\mathcal D_0$, we have $k^*D\simeq\varnothing$, so~\lk{equation.A.10}{Equation\nobreakspace A.10\null } and \cite[{Lemma~A.9.15, p.~1461}]{Lur17} give $i^*\Psi_U(D)\simeq\Psi_Z(\varnothing)\simeq\varnothing$; hence $\pi^*i^*\Psi_U(D)\simeq\varnothing$, so $\Psi_U(D)\in\mathcal C_0$ by the dual of \cite[{Remark~A.8.5, p.~1445}]{Lur17}.
    Under the equivalences $j^*\colon\mathcal D_0\xrightarrow{\simeq}\mathcal D(U')$ and $j^*\colon\mathcal C_0\xrightarrow{\simeq}\mathcal C(U')$,~\lk{equation.A.10}{Equation\nobreakspace A.10\null } identifies $\Psi_U|_{\mathcal D_0}$ with the equivalence $\Psi_{U'}$ of Step~1.
  \item Because $Z$ is paracompact and locally of singular shape, \cite[{Theorem~A.4.19, p.~1421}]{Lur17} implies that $\Psi_Z\colon\mathcal D(Z)\to\Shv(Z)$ is fully faithful with essential image the $\infty$-category $\Shv^{\mathrm{lc}}(Z)$ of locally constant sheaves on $Z$.
    Since $\pi^*\colon\Shv(Z)\hookrightarrow\Shv(U)$ is fully faithful and $i^*\pi^*\simeq\id_{\Shv(Z)}$, a sheaf $G\in\Shv(Z)$ satisfies $\pi^*G\in\mathcal C(U)$ if and only if $G\in\Shv^{\mathrm{lc}}(Z)$, so $\pi^*$ restricts to an equivalence $\Shv^{\mathrm{lc}}(Z)\xrightarrow{\simeq}\mathcal C_1$.
    Because $r^*\colon\mathcal D(Z)\xrightarrow{\simeq}\mathcal D_1$ is an equivalence by Step~2, to prove that $\Psi_U$ restricts to an equivalence $\mathcal D_1\to\mathcal C_1$ it suffices to construct a natural transformation $\varphi\colon\pi^*\Psi_Z\to\Psi_U r^*$ and show that $\varphi_F$ is an equivalence for every $F\in\mathcal D(Z)$.

    Under \cite[{Construction~A.9.2, p.~1457}]{Lur17}, $\mathcal D(Z)$ and $\mathcal D(U)$ identify with left fibrations over $\Sing(Z)$ and $\Sing^A(U)$, and $r^*$ corresponds to pullback $Y\mapsto r^*(Y):=Y\times_{\Sing(Z)}\Sing^A(U)$ along $r\colon\Sing^A(U)\to\Sing(Z)$.
    For every open $F_\sigma$ subset $W\subseteq Z$ and every left fibration $Y\to\Sing(Z)$, precomposition with $r|_{\Sing^A(\pi^{-1}W)}\colon\Sing^A(\pi^{-1}W)\to\Sing(W)$ defines a natural map of Kan complexes
    \[
      \theta_Z(W,Y)=\Fun_{\Sing(Z)}\bigl(\Sing(W),Y\bigr)
      \longrightarrow
      \Fun_{\Sing^A(U)}\bigl(\Sing^A(\pi^{-1}W),r^*(Y)\bigr)
      =\theta_U\bigl(\pi^{-1}W,r^*(Y)\bigr).
    \]
    Passing to nerves defines a natural transformation $\alpha_{U,Z}\colon\Psi_Z\to\pi_*\Psi_U r^*$ in $\Shv(Z)$, whose transpose under $\pi^*\dashv\pi_*$ is the comparison transformation $\varphi\colon\pi^*\Psi_Z\to\Psi_U r^*$.

    Fix $F\in\mathcal D(Z)$.
    Both $\pi^*\Psi_Z(F)$ and $\Psi_U(r^*F)$ lie in $\mathcal C(U)$ and are therefore hypercomplete by \cite[{Proposition~A.5.9, p.~1422}]{Lur17}.
    By \cite[{Lemma~A.3.9, p.~1416}]{Lur17}, it suffices to show that for every $b\in A$ and every point $x\in U_b$, the stalk $x^*(\varphi_F)$ is an equivalence in $\Spa$.
    By \cite[{Lemma~A.5.16, p.~1425}]{Lur17}, choose an open $F_\sigma$ neighbourhood $V\subseteq U$ of $x$ homeomorphic as an $A$-stratified space to $Z'\times C(Y')$, where $Z'=V_b$ is the full $b$-stratum of $V$ and $Y'$ is $A_{>b}$-stratified.
    Let $u\colon V\hookrightarrow U$ and $v\colon V_b\hookrightarrow V$ be the inclusions, set $\pi_V:=\pi\circ u\colon V\to Z$ and $q:=\pi_V\circ v\colon V_b\to Z$, and write $\tilde u\colon\Sing^A(V)\to\Sing^A(U)$, $\tilde v\colon\Sing(V_b)\to\Sing^A(V)$, $r_V:=r\circ\tilde u\colon\Sing^A(V)\to\Sing(Z)$, and $\tilde q:=r_V\circ\tilde v\colon\Sing(V_b)\to\Sing(Z)$ for the induced maps on exit-path $\infty$-categories.
    By \cite[{Remark~A.5.18, p.~1426}]{Lur17}, $V_b\cong Z'$ is paracompact and locally of singular shape.
    For every open $F_\sigma$ subset $W\subseteq Z$, the precomposition maps along $\Sing(q^{-1}W)\xrightarrow{\tilde v}\Sing^A(\pi_V^{-1}W)\xrightarrow{\tilde u}\Sing^A(\pi^{-1}W)\xrightarrow{r}\Sing(W)$ compose to precomposition along $\tilde q$.
    Transposing under $q^*\simeq v^*u^*\pi^*\dashv\pi_*u_*v_*=q_*$ therefore identifies the composite
    \[
      q^*\Psi_Z(F)
      \simeq v^*u^*\pi^*\Psi_Z(F)
      \xrightarrow{\ v^*u^*(\varphi_F)\ }
      v^*u^*\Psi_U(r^*F)
      \xrightarrow{\ v^*(\varphi_{V,U})\ }
      v^*\Psi_V(r_V^*F)
      \xrightarrow{\ \varphi_{V_b,V}\ }
      \Psi_{V_b}(\tilde q^*F)
    \]
    with the comparison map $\varphi_{V_b,Z}\colon q^*\Psi_Z(F)\to\Psi_{V_b}(\tilde q^*F)$ for the continuous map $q\colon V_b\to Z$ between spaces with the trivial stratification.
    Here $\varphi_{V,U}$ is an equivalence by \cite[{Example~A.9.8, p.~1459}]{Lur17} because $V\subseteq U$ is an open $F_\sigma$ subset, $\varphi_{V_b,V}$ is an equivalence by \cite[{Lemma~A.9.9, p.~1459}]{Lur17} because $V_b$ is a paracompact full stratum of $V$, and $\varphi_{V_b,Z}$ is an equivalence by \cite[{Proposition~A.9.16, p.~1462}]{Lur17} because $V_b$ and $Z$ are paracompact and locally of singular shape with the trivial stratification.
    By two-out-of-three, $v^*u^*(\varphi_F)$ is an equivalence in $\Shv(V_b)$, so taking the stalk at $x\in V_b$ shows that $x^*(\varphi_F)$ is an equivalence in $\Spa$.
  \item Let $\alpha\colon j_!j^*D\to D$ be the counit for $D\in\mathcal D_1$.
    Then $\Psi_U(j_!j^*D)\in\mathcal C_0$ by~\textup{(a)}, and $j^*\Psi_U(\alpha)$ is an equivalence by~\lk{equation.A.10}{Equation\nobreakspace A.10\null }.
    Since $j_!\colon\mathcal C(U')\hookrightarrow\mathcal C(U)$ is fully faithful with essential image $\mathcal C_0$, $\Psi_U(\alpha)$ is the $\mathcal C_0$-colocalization counit for $\Psi_U(D)$.
\end{enumerate}
By the dual of \cite[{Proposition~A.8.14, p.~1450}]{Lur17}, $\Psi_U$ is an equivalence.
\end{proof}

\begin{theorem}[{Exodromy commutes with restriction to open $F_\sigma$ subsets (\cite[{Example~A.9.8, p.~1459}]{Lur17})}]
\label{src:exit-ha-exodromy-restriction}
Under the hypotheses of \lk{theorem.A.12.3}{Theorem\nobreakspace A.12.3\null }, let $U\subseteq X$ be an open $F_\sigma$ subset (in particular, every open subset when $X$ is metrizable).
By \cite[{Example~A.9.8, p.~1459}]{Lur17}, the exodromy equivalence $\operatorname{Exo}$ of \lk{theorem.A.12.3}{Theorem\nobreakspace A.12.3\null } intertwines open restriction $\Shv_A^{\mathrm{cbl}}(X)\to\Shv_A^{\mathrm{cbl}}(U)$ with precomposition along $\Sing^A(U)\to\Sing^A(X)$.
\end{theorem}

\section{Total positivity and sign variation}\label{sec:anchor-total-positivity}

The geometric Gray product uses classical total positivity results (cf.\ \cite[{Chapters~1--2}]{FJ11} and \cite[{Lemma~3.1}]{BK23}), collected here in the exact formulations needed.

\begin{proposition}[{The strict Gantmakher--Krein theorem (\cite[{Theorem~1.1(ii)}]{Kar17})}]
\label{src:ggray-strict-gantmakher-krein}
Let $1\leq q\leq n$, let $M$ be a real $n\times q$ matrix of rank $q$, and let $W\subseteq\R^n$ be its column span.
Then the maximal minors $\det M[I;\,1,\ldots,q]$ over all $q$-subsets $I\subseteq\{1,\ldots,n\}$ are nonzero of a common sign if and only if every nonzero $v\in W$ satisfies $\overline{\operatorname{var}}(v)\leq q-1$ (\lk{definition.24.2.2}{Definition\nobreakspace 24.2.2\null }, \cite[{Theorem~1.1(ii)}]{Kar17}).
\end{proposition}

\begin{theorem}[Loewner--Whitney factorization]
\label{src:ggray-fz00-loewner-whitney}
Every invertible totally nonnegative matrix is a product of elementary Jacobi matrices with nonnegative entries \cite[{Loewner--Whitney theorem}]{FZ00}.
\end{theorem}

\begin{lemma}[{Sign alternation and complementary Pl\"ucker coordinates (\cite[{Lemma~1.11}]{Kar17})}]
\label{src:ggray-kar17-dual-translation}
Let $n\geq1$, let $0\leq q\leq n$, and let $\operatorname{alt}\colon\R^n\to\R^n$ multiply coordinate $i$ by $(-1)^{i-1}$.
For every nonzero $w\in\R^n$, the sign variations of \lk{definition.24.2.2}{Definition\nobreakspace 24.2.2\null } satisfy the identity
\[
  \operatorname{var}(w)+\overline{\operatorname{var}}(\operatorname{alt}w)=n-1.
\]
For every $q$-plane $V\subseteq\R^n$, compatible choices of representatives for the Pl\"ucker coordinates (taking subsets in increasing order) satisfy the identity
\[
  \Delta_I(V)=\Delta_{\{1,\ldots,n\}\setminus I}\bigl(\operatorname{alt}(V^\perp)\bigr)
  \qquad (I\subseteq\{1,\ldots,n\},\ \lvert I\rvert=q).
\]
\end{lemma}
\begin{proof}[prf:ggray-kar17-dual-translation]
\emph{Step~1: the sign-alternation identity.}
Let $w\in\R^n$ be nonzero.
For every sign completion $s\in\{\pm1\}^n$ of $w$ (\lk{definition.24.2.2}{Definition\nobreakspace 24.2.2\null }), define $t\in\{\pm1\}^n$ by $t_i:=(-1)^{i-1}s_i$ ($1\leq i\leq n$).
Since $t_i(\operatorname{alt}w)_i=s_iw_i$ for every $1\leq i\leq n$, the involution $s\mapsto t$ restricts to a bijection from the sign completions of $w$ to the sign completions of $\operatorname{alt}w$.
For every $1\leq i<n$, we have $t_it_{i+1}=-s_is_{i+1}$, so $t_i\neq t_{i+1}$ if and only if $s_i=s_{i+1}$.
Hence each pair $(s,t)$ satisfies the complementary count
\[
  \#\{1\leq i<n:s_i\neq s_{i+1}\}+\#\{1\leq i<n:t_i\neq t_{i+1}\}=n-1.
\]
Minimizing the first term over all sign completions $s$ of $w$ maximizes the second term over all sign completions $t$ of $\operatorname{alt}w$; hence $\operatorname{var}(w)+\overline{\operatorname{var}}(\operatorname{alt}w)=n-1$.

\emph{Step~2: complementary Pl\"ucker coordinates.}
Let $V\subseteq\R^n$ be a $q$-plane ($0\leq q\leq n$).
If $q=0$ or $q=n$, each of $V$ and $\operatorname{alt}(V^\perp)$ has a single Pl\"ucker coordinate, so the identity holds with equal nonzero representatives.
Assume now that $1\leq q\leq n-1$, and choose a $q\times n$ real matrix $A$ with row space $V$ and an $(n-q)\times n$ real matrix $B$ with row space $V^\perp$.
Then $AB^{\mathsf T}=0$, and the $n\times n$ matrix $M:=\binom{A}{B}$ satisfies $MM^{\mathsf T}=\operatorname{diag}(AA^{\mathsf T},BB^{\mathsf T})$, which is positive definite; in particular $\det(BB^{\mathsf T})>0$ and $\det M\neq0$.

Fix a $q$-subset $I=\{i_1<\cdots<i_q\}\subseteq\{1,\ldots,n\}$, and write $I^c=\{j_1<\cdots<j_{n-q}\}$ for $\{1,\ldots,n\}\setminus I$.
Let $E_I$ be the $q\times n$ matrix whose $r$-th row is the standard basis row vector $e_{i_r}^{\mathsf T}$ ($1\leq r\leq q$), and let $A_I$ and $B_I$ be the submatrices of $A$ and $B$ on the columns indexed by $I$.
Right multiplication by $M^{\mathsf T}=(A^{\mathsf T}\;\;B^{\mathsf T})$ gives the block identity
\[
  \begin{pmatrix}E_I\\ B\end{pmatrix}
  \begin{pmatrix}A^{\mathsf T} & B^{\mathsf T}\end{pmatrix}
  =
  \begin{pmatrix}A_I^{\mathsf T} & B_I^{\mathsf T}\\ 0 & BB^{\mathsf T}\end{pmatrix}.
\]
Permuting the columns of $\binom{E_I}{B}$ by the permutation $\sigma=(i_1,\ldots,i_q,j_1,\ldots,j_{n-q})$ produces the block lower-triangular matrix $\bigl(\begin{smallmatrix}I_q & 0\\ B_I & B_{I^c}\end{smallmatrix}\bigr)$ of determinant $\Delta_{I^c}(B)$, and $\sigma$ has $\sum_{r=1}^q(i_r-r)=\sum_{i\in I}i-\binom{q+1}{2}$ inversions.
Taking determinants in the block identity therefore gives the relation
\[
  \Delta_I(A)\cdot\det(BB^{\mathsf T})
  =
  \det(M)\cdot(-1)^{\sum_{i\in I}i-\binom{q+1}{2}}\,\Delta_{I^c}(B).
\]
Let $B'$ be obtained from $B$ by multiplying column $j$ by $(-1)^{j-1}$ for each $1\leq j\leq n$, so that $B'$ has row space $\operatorname{alt}(V^\perp)$.
Since $\sum_{j\in I^c}(j-1)=\binom{n}{2}+q-\sum_{i\in I}i$, we have $\Delta_{I^c}(B')=(-1)^{\binom{n}{2}+q-\sum_{i\in I}i}\,\Delta_{I^c}(B)$, and substituting into the previous relation gives the identity
\[
  \Delta_I(A)
  =
  \frac{\det M}{\det(BB^{\mathsf T})}\,(-1)^{\binom{n}{2}+q-\binom{q+1}{2}}\,\Delta_{I^c}(B').
\]
The prefactor is nonzero and independent of $I$, so rescaling the Pl\"ucker coordinates of $\operatorname{alt}(V^\perp)$ by this prefactor gives $\Delta_I(V)=\Delta_{I^c}(\operatorname{alt}(V^\perp))$ for every $q$-subset $I\subseteq\{1,\ldots,n\}$.
\end{proof}

\section{Model-dependent arguments}\label{sec:anchor-model-dependent}

The cell calculations in \lk{subsection.1.1.1}{Subsection\nobreakspace 1.1.1\null } and the attachment calculus in \lk{section.2.2}{Section\nobreakspace 2.2\null }, \lk{section.2.3}{Section\nobreakspace 2.3\null }, and \lk{section.2.4}{Section\nobreakspace 2.4\null } use reduced complete $n$-fold Segal spaces.
The comparison proofs use models in \lk{proposition.5.3.7}{Proposition\nobreakspace 5.3.7\null }, \lk{theorem.5.3.28}{Theorem\nobreakspace 5.3.28\null }, \lk{construction.7.1.33}{Construction\nobreakspace 7.1.33\null }, and \lk{proposition.7.1.32}{Proposition\nobreakspace 7.1.32\null }.
The suspension nerve computation is in \lk{construction.4.1.1}{Construction\nobreakspace 4.1.1\null } and \lk{lemma.4.1.2}{Lemma\nobreakspace 4.1.2\null }.
Pasting computads use the model in the globe test (\lk{lemma.6.1.4}{Lemma\nobreakspace 6.1.4\null }), the lower-row calculation (\lk{lemma.6.2.8}{Lemma\nobreakspace 6.2.8\null }), and the layer decomposition (\lk{theorem.6.2.11}{Theorem\nobreakspace 6.2.11\null }).
The attachment formulas of \lk{theorem.2.4.13}{Theorem\nobreakspace 2.4.13\null } supply the arguments on the lower row and on linearization.
The directed-interval proof \lk{section*.628}{Proof of\space Lemma\nobreakspace 6.6.4\null } uses the outer Segal nerve.
The occurrence arguments use direction-one completeness in \lk{lemma.7.3.3}{Lemma\nobreakspace 7.3.3\null } and the outer Segal nerve in the equal-endpoint case of \lk{section*.766}{Proof of\space Proposition\nobreakspace 7.3.11\null }.
The active-necklace arguments use models in \lk{section.8.5}{Section\nobreakspace 8.5\null }, \lk{lemma.8.8.1}{Lemma\nobreakspace 8.8.1\null }, the strict comparison in \lk{section*.938}{Proof of\space Lemma\nobreakspace 8.6.2\null }, and \lk{proposition.8.9.6}{Proposition\nobreakspace 8.9.6\null }.

The exit construction uses a bisimplicial model in \lk{section.20.4}{Section\nobreakspace 20.4\null }.

\endgroup 

\backmatter
\phantomsection\addcontentsline{toc}{chapter}{\bibname}
\begingroup
\raggedright
\linespread{0.95}\selectfont
\emergencystretch=1.5em
\newcommand{\etalchar}[1]{$^{#1}$}

\endgroup

\begin{thebibliography}{BEBdBP24}

\bibitem[AF15]{AF15}
David Ayala and John Francis.
\newblock Factorization homology of topological manifolds.
\newblock {\em Journal of Topology}, 8(4):1045--1084, October 2015.

\bibitem[AF18]{AF18}
David Ayala and John Francis.
\newblock Flagged higher categories.
\newblock In {\em Topology and Quantum Theory in Interaction}, pages 137--173.
  American Mathematical Society, 2018.

\bibitem[AFR18a]{AFR18a}
David Ayala, John Francis, and Nick Rozenblyum.
\newblock Factorization homology {I}: Higher categories.
\newblock {\em Advances in Mathematics}, 333:1042--1177, July 2018.

\bibitem[AFR18b]{AFR18b}
David Ayala, John Francis, and Nick Rozenblyum.
\newblock A stratified homotopy hypothesis.
\newblock {\em Journal of the European Mathematical Society}, 21(4):1071--1178,
  December 2018.

\bibitem[AFT17]{AFT17}
David Ayala, John Francis, and Hiro~Lee Tanaka.
\newblock Local structures on stratified spaces.
\newblock {\em Advances in Mathematics}, 307:903--1028, February 2017.

\bibitem[AGG15]{AGG15}
Dimitri Ara, Moritz Groth, and Javier~J. Guti{\'{e}}rrez.
\newblock On autoequivalences of the {$(\infty,1)$}-category of
  {$\infty$}-operads.
\newblock {\em Mathematische Zeitschrift}, 281(3-4):807--848, September 2015.

\bibitem[Aki69]{Aki69}
Ethan Akin.
\newblock Manifold phenomena in the theory of polyhedra.
\newblock {\em Transactions of the American Mathematical Society}, 143:413,
  1969.

\bibitem[AL20]{AL20}
Dimitri Ara and Maxime Lucas.
\newblock The folk model category structure on strict {$\omega$}-categories is
  monoidal.
\newblock {\em Theory and Applications of Categories}, 35:745--808, 2020.

\bibitem[AM20]{AM20}
Dimitri Ara and Georges Maltsiniotis.
\newblock Joint et tranches pour les {$\infty$}-cat{\'{e}}gories strictes.
\newblock {\em M{\'{e}}moires de la Soci{\'{e}}t{\'{e}} Math{\'{e}}matique de
  France}, 165:1--213, 2020.

\bibitem[Bat98]{Bat98}
M.~A. Batanin.
\newblock Monoidal globular categories as a natural environment for the theory
  of weakn-categories.
\newblock {\em Advances in Mathematics}, 136(1):39--103, June 1998.

\bibitem[Bat10]{Bat10}
Michael~A. Batanin.
\newblock Locally constant {$n$}-operads as higher braided operads.
\newblock {\em Journal of Noncommutative Geometry}, 4(2):237--263, March 2010.

\bibitem[BD95]{BD95}
John~C. Baez and James Dolan.
\newblock Higher-dimensional algebra and topological quantum field theory.
\newblock {\em Journal of Mathematical Physics}, 36(11):6073--6105, November
  1995.

\bibitem[BD98]{BD98}
John~C. Baez and James Dolan.
\newblock Higher-dimensional algebra {III}.n-categories and the algebra of
  opetopes.
\newblock {\em Advances in Mathematics}, 135(2):145--206, May 1998.

\bibitem[BEBdBP24]{BEBdBP24}
Daniel Berwick-Evans, Pedro Boavida~de Brito, and Dmitri Pavlov.
\newblock Classifying spaces of infinity-sheaves.
\newblock {\em Algebraic \& Geometric Topology}, 24(9):4891--4937, December
  2024.

\bibitem[B{\'{e}}n67]{Bén67}
Jean B{\'{e}}nabou.
\newblock Introduction to bicategories.
\newblock In {\em Reports of the Midwest Category Seminar}, pages 1--77.
  Springer Berlin Heidelberg, 1967.

\bibitem[Ber02]{Ber02}
Clemens Berger.
\newblock A cellular nerve for higher categories.
\newblock {\em Advances in Mathematics}, 169(1):118--175, July 2002.

\bibitem[Ber07]{Ber07}
Clemens Berger.
\newblock Iterated wreath product of the simplex category and iterated loop
  spaces.
\newblock {\em Advances in Mathematics}, 213(1):230--270, August 2007.

\bibitem[BHS25]{BHS25}
Shaul Barkan, Rune Haugseng, and Jan Steinebrunner.
\newblock Envelopes for algebraic patterns.
\newblock {\em Algebraic \& Geometric Topology}, 25(9):5319--5388, December
  2025.

\bibitem[BK23]{BK23}
Anthony~M. Bloch and Steven~N. Karp.
\newblock On two notions of total positivity for partial flag varieties.
\newblock {\em Advances in Mathematics}, 414:108855, February 2023.

\bibitem[BMS24]{BMS24}
John~W. Barrett, Catherine Meusburger, and Gregor Schaumann.
\newblock {G}ray categories with duals and their diagrams.
\newblock {\em Advances in Mathematics}, 450:109740, July 2024.

\bibitem[BMW12]{BMW12}
Clemens Berger, Paul-Andr{\'{e}} Melli{\`{e}}s, and Mark Weber.
\newblock Monads with arities and their associated theories.
\newblock {\em Journal of Pure and Applied Algebra}, 216(8-9):2029--2048,
  August 2012.

\bibitem[BR13]{BR13}
Julia~E. Bergner and Charles Rezk.
\newblock Comparison of models for
  ({\ensuremath{\infty}}\emph{,n})--categories, {I}.
\newblock {\em Geometry \& Topology}, 17(4):2163--2202, July 2013.

\bibitem[BR20]{BR20}
Julia~E. Bergner and Charles Rezk.
\newblock Comparison of models for ({\ensuremath{\infty}},n)-categories, {II}.
\newblock {\em Journal of Topology}, 13(4):1554--1581, September 2020.

\bibitem[Bre93]{Bre93}
Glen~E. Bredon.
\newblock {\em Topology and Geometry}.
\newblock Graduate Texts in Mathematics. Springer New York, 1993.

\bibitem[Bry01]{Bry01}
J.~Bryant.
\newblock Piecewise linear topology.
\newblock In {\em Handbook of Geometric Topology}, pages 219--259. Elsevier,
  2001.

\bibitem[BS25]{BS25}
Shaul Barkan and Jan Steinebrunner.
\newblock Segalification and the {B}oardman--{V}ogt tensor product.
\newblock {\em Algebraic \& Geometric Topology}, 25(9):5439--5462, December
  2025.

\bibitem[BS26]{BS26}
Shaul Barkan and Jan Steinebrunner.
\newblock The equifibered approach to {\ensuremath{\infty}}-properads.
\newblock {\em Advances in Mathematics}, 487:110755, March 2026.

\bibitem[BSP21]{BSP21}
Clark Barwick and Christopher Schommer-Pries.
\newblock On the unicity of the theory of higher categories.
\newblock {\em Journal of the American Mathematical Society}, 34(4):1011--1058,
  April 2021.

\bibitem[Bur93]{Bur93}
Albert Burroni.
\newblock Higher-dimensional word problems with applications to equational
  logic.
\newblock {\em Theoretical Computer Science}, 115(1):43--62, July 1993.

\bibitem[BV73]{BV73}
J.~M. Boardman and R.~M. Vogt.
\newblock {\em Homotopy Invariant Algebraic Structures on Topological Spaces}.
\newblock Lecture Notes in Mathematics. Springer Berlin Heidelberg, 1973.

\bibitem[Cam22]{Cam22}
Tim Campion.
\newblock Cubes are dense in {$(\infty,\infty)$}-categories.
\newblock arXiv:2209.09376, 2022.

\bibitem[Cam23a]{Cam23b}
Timothy Campion.
\newblock The {G}ray tensor product of {$(\infty,n)$}-categories.
\newblock arXiv:2311.00205, 2023.

\bibitem[Cam23b]{Cam23c}
Timothy Campion.
\newblock An {$(\infty,n)$}-categorical pasting theorem.
\newblock arXiv:2311.00200, 2023.

\bibitem[CH21]{CH21}
Hongyi Chu and Rune Haugseng.
\newblock Homotopy-coherent algebra via {S}egal conditions.
\newblock {\em Advances in Mathematics}, 385:107733, July 2021.

\bibitem[Cha26]{Cha26}
Cl{\'{e}}mence Chanavat.
\newblock A strengthened {$(\infty, n)$}-categorical pasting theorem.
\newblock arXiv:2603.22242, 2026.

\bibitem[CJY03]{CJY03}
Ralph~L. Cohen, John D.~S. Jones, and Jun Yan.
\newblock The loop homology algebra of spheres and projective spaces.
\newblock In {\em Categorical Decomposition Techniques in Algebraic Topology},
  pages 77--92. Birkh{\"{a}}user Basel, 2003.

\bibitem[CKM25]{CKM25}
Tim Campion, Krzysztof Kapulkin, and Yuki Maehara.
\newblock A cubical model for ({\ensuremath{\infty}},n)-categories.
\newblock {\em Geometry \& Topology}, 29(3):1115--1170, May 2025.

\bibitem[Col18]{Col18}
Tobias Columbus.
\newblock 2-categorical aspects of quasi-categories.
\newblock 2018.

\bibitem[DD21]{DD21}
Christoph Dorn and Christopher~L. Douglas.
\newblock Framed combinatorial topology.
\newblock arXiv:2112.14700, 2021.

\bibitem[DD22]{DD22}
Christoph Dorn and Christopher~L. Douglas.
\newblock Manifold diagrams and tame tangles.
\newblock arXiv:2208.13758, 2022.

\bibitem[DI04]{DI04}
Daniel Dugger and Daniel~C. Isaksen.
\newblock Topological hypercovers and {$\mathbb{A}^1$}-realizations.
\newblock {\em Mathematische Zeitschrift}, 246(4):667--689, April 2004.

\bibitem[Dor18]{Dor18}
Christoph Dorn.
\newblock {\em Associative n-categories}.
\newblock PhD thesis, University of Oxford, 2018.

\bibitem[Dri98]{Dri98}
L.~P. D. van~den Dries.
\newblock {\em Tame Topology and O-minimal Structures}.
\newblock Cambridge University Press, May 1998.

\bibitem[DS11]{DS11}
Daniel Dugger and David~I. Spivak.
\newblock Rigidification of quasi-categories.
\newblock {\em Algebraic \& Geometric Topology}, 11(1):225--261, January 2011.

\bibitem[Dun88]{Dun88}
Gerald Dunn.
\newblock Tensor product of operads and iterated loop spaces.
\newblock {\em Journal of Pure and Applied Algebra}, 50(3):237--258, February
  1988.

\bibitem[FJ11]{FJ11}
Shaun~M. Fallat and Charles~R. Johnson.
\newblock {\em Totally Nonnegative Matrices}.
\newblock Princeton University Press, May 2011.

\bibitem[FN62]{FN62}
Edward Fadell and Lee Neuwirth.
\newblock Configuration spaces.
\newblock {\em Mathematica Scandinavica}, 10:111--118, June 1962.

\bibitem[For22]{For22}
Simon Forest.
\newblock Unifying notions of pasting diagrams.
\newblock {\em Higher Structures}, 6(1):1--79, July 2022.

\bibitem[Fri20]{Fri20}
Greg Friedman.
\newblock {\em Singular Intersection Homology}.
\newblock Cambridge University Press, September 2020.

\bibitem[FV15]{FV15}
Z.~Fiedorowicz and R.~M. Vogt.
\newblock An additivity theorem for the interchange of {$E_{n}$} structures.
\newblock {\em Advances in Mathematics}, 273:421--484, March 2015.

\bibitem[FZ00]{FZ00}
Sergey Fomin and Andrei Zelevinsky.
\newblock Total positivity: Tests and parametrizations.
\newblock {\em The Mathematical Intelligencer}, 22(1):23--33, December 2000.

\bibitem[GCKT18]{GCKT18}
Imma G{\'{a}}lvez-Carrillo, Joachim Kock, and Andrew Tonks.
\newblock Decomposition spaces, incidence algebras and {M}{\"{o}}bius inversion
  {I}: Basic theory.
\newblock {\em Advances in Mathematics}, 331:952--1015, June 2018.

\bibitem[GH15]{GH15}
David Gepner and Rune Haugseng.
\newblock Enriched {\ensuremath{\infty}}-categories via non-symmetric
  {\ensuremath{\infty}}-operads.
\newblock {\em Advances in Mathematics}, 279:575--716, July 2015.

\bibitem[GJ09]{GJ09}
Paul~G. Goerss and John~F. Jardine.
\newblock {\em Simplicial Homotopy Theory}.
\newblock Birkh{\"{a}}user Basel, 2009.

\bibitem[GL25]{GL25a}
Mauricio G{\'{o}}mez~L{\'{o}}pez.
\newblock The homotopy type of the {PL} cobordism category, {I}.
\newblock {\em Algebraic \& Geometric Topology}, 25(5):2527--2611, September
  2025.

\bibitem[GPS95]{GPS95}
R.~Gordon, A.~J. Power, and Ross Street.
\newblock Coherence for tricategories.
\newblock {\em Memoirs of the American Mathematical Society}, 117(558), 1995.

\bibitem[Gra74]{Gra74}
John~W. Gray.
\newblock {\em Formal Category Theory: Adjointness for 2-Categories}.
\newblock Lecture Notes in Mathematics. Springer Berlin Heidelberg, 1974.

\bibitem[Gro61]{Gro61}
Alexander Grothendieck.
\newblock Techniques de construction et th{\'e}or{\`e}mes d'existence en
  g{\'e}om{\'e}trie alg{\'e}brique {III}: pr{\'e}sch{\'e}mas quotients.
\newblock In {\em S{\'e}minaire Bourbaki: Ann{\'e}es 1960/61, Expos{\'e}s
  205--222}, number~6 in S{\'e}minaire Bourbaki, pages 99--118. Soci{\'e}t{\'e}
  math{\'e}matique de France, 1961.
\newblock Expos{\'e} no. 212.

\bibitem[GRW17]{GRW17}
S{\o}ren Galatius and Oscar Randal-Williams.
\newblock Homological stability for moduli spaces of high dimensional
  manifolds. {I}.
\newblock {\em Journal of the American Mathematical Society}, 31(1):215--264,
  June 2017.

\bibitem[GU71]{GU71}
Peter Gabriel and Friedrich Ulmer.
\newblock {\em Lokal pr{\"{a}}sentierbare Kategorien}.
\newblock Lecture Notes in Mathematics. Springer Berlin Heidelberg, 1971.

\bibitem[Gue20]{Gue20}
L{\'{e}}onard Guetta.
\newblock Polygraphs and discrete {C}onduch{\'{e}}
  {\ensuremath{\omega}}-functors.
\newblock {\em Higher Structures}, 4(2):134--166, June 2020.

\bibitem[Had24]{Had24}
Amar Hadzihasanovic.
\newblock Combinatorics of higher-categorical diagrams.
\newblock arXiv:2404.07273, 2024.

\bibitem[Hat02]{Hat02}
Allen Hatcher.
\newblock {\em Algebraic Topology}.
\newblock Cambridge University Press, Cambridge, 2002.

\bibitem[Hau15]{Hau15}
Rune Haugseng.
\newblock Rectification of enriched {\ensuremath{\infty}}-categories.
\newblock {\em Algebraic \& Geometric Topology}, 15(4):1931--1982, September
  2015.

\bibitem[Hau17]{Hau17}
Rune Haugseng.
\newblock On the equivalence between {$\Theta _{n}$}-spaces and iterated
  {S}egal spaces.
\newblock {\em Proceedings of the American Mathematical Society},
  146(4):1401--1415, December 2017.

\bibitem[Hau21]{Hau21}
Rune Haugseng.
\newblock {S}egal spaces, spans, and semicategories.
\newblock {\em Proceedings of the American Mathematical Society},
  149(3):961--975, January 2021.

\bibitem[Hei23]{Hei23}
Lukas Heidemann.
\newblock Framed combinatorial topology with labels in {$\infty$}-categories.
\newblock arXiv:2305.06288, 2023.

\bibitem[Hei24]{Hei24}
Lukas~Valentin Heidemann.
\newblock {\em Manifold diagrams for higher categories}.
\newblock PhD thesis, University of Oxford, 2024.

\bibitem[Hen19]{Hen19}
Simon Henry.
\newblock Non-unital polygraphs form a presheaf category.
\newblock {\em Higher Structures}, 3(1):248--291, March 2019.

\bibitem[HGN17]{HGN17}
Rune Haugseng, David Gepner, and Thomas Nikolaus.
\newblock Lax colimits and free fibrations in {$\infty$}-categories.
\newblock {\em Documenta Mathematica}, 22:1225--1266, 2017.

\bibitem[HK26]{HK26}
Philip Hackney and Joachim Kock.
\newblock Culf maps and edgewise subdivision.
\newblock {\em Transactions of the American Mathematical Society},
  379(4):2955--3007, January 2026.

\bibitem[HL23]{HL23}
Simon Henry and F{\'{e}}lix Loubaton.
\newblock An inductive model structure for strict {$\infty$}-categories.
\newblock arXiv:2301.11424, 2023.

\bibitem[HORR22]{HORR22}
Philip Hackney, Viktoriya Ozornova, Emily Riehl, and Martina Rovelli.
\newblock An ({\ensuremath{\infty}},2)-categorical pasting theorem.
\newblock {\em Transactions of the American Mathematical Society},
  376(1):555--597, October 2022.

\bibitem[HRV22]{HRV22}
Lukas Heidemann, David Reutter, and Jamie Vicary.
\newblock Zigzag normalisation for associative n-categories.
\newblock In {\em Proceedings of the 37th Annual ACM/IEEE Symposium on Logic in
  Computer Science}, LICS '22, pages 1--13. ACM, August 2022.

\bibitem[Jar04]{Jar04}
J.~F. Jardine.
\newblock Simplicial approximation.
\newblock {\em Theory and Applications of Categories}, 12:34--72, 2004.

\bibitem[Joh89]{Joh89}
Michael Johnson.
\newblock The combinatorics of n-categorical pasting.
\newblock {\em Journal of Pure and Applied Algebra}, 62(3):211--225, December
  1989.

\bibitem[Joy02]{Joy02}
A.~Joyal.
\newblock Quasi-categories and {K}an complexes.
\newblock {\em Journal of Pure and Applied Algebra}, 175(1-3):207--222,
  November 2002.

\bibitem[JS91]{JS91}
Andr{\'{e}} Joyal and Ross Street.
\newblock The geometry of tensor calculus, {I}.
\newblock {\em Advances in Mathematics}, 88(1):55--112, July 1991.

\bibitem[JS93]{JS93}
A.~Joyal and R.~Street.
\newblock Braided tensor categories.
\newblock {\em Advances in Mathematics}, 102(1):20--78, November 1993.

\bibitem[JT07]{JT07}
Andr{\'{e}} Joyal and Myles Tierney.
\newblock Quasi-categories vs {S}egal spaces.
\newblock In {\em Categories in Algebra, Geometry and Mathematical Physics},
  pages 277--326. American Mathematical Society, 2007.

\bibitem[Jur26]{Jur26}
Branko Juran.
\newblock On orthogonal factorization systems and double categories.
\newblock {\em Journal of Pure and Applied Algebra}, 230(5):108234, May 2026.

\bibitem[Kar17]{Kar17}
Steven~N. Karp.
\newblock Sign variation, the {G}rassmannian, and total positivity.
\newblock {\em Journal of Combinatorial Theory, Series A}, 145:308--339,
  January 2017.

\bibitem[Law63]{Law63}
F.~William Lawvere.
\newblock Functorial semantics of algebraic theories.
\newblock {\em Proceedings of the National Academy of Sciences},
  50(5):869--872, November 1963.

\bibitem[Lei02]{Lei02}
Tom Leinster.
\newblock A survey of definitions of n-category.
\newblock {\em Theory and Applications of Categories}, 10:1--70, 2002.

\bibitem[LMGR{\etalchar{+}}24]{LMGR+24}
Yu~Leon Liu, Aaron Mazel-Gee, David Reutter, Catharina Stroppel, and Paul
  Wedrich.
\newblock A braided monoidal {$(\infty,2)$}-category of {S}oergel bimodules.
\newblock arXiv:2401.02956, 2024.

\bibitem[Lou24]{Lou24}
F{\'{e}}lix Loubaton.
\newblock Categorical theory of {$(\infty,{\ensuremath{\omega}})$}-categories.
\newblock arXiv:2406.05425, 2024.

\bibitem[Lou25]{Lou25}
F{\'{e}}lix Loubaton.
\newblock Effectivity of generalized double {$\infty$}-categories.
\newblock arXiv:2503.19242, 2025.

\bibitem[Lur08]{Lur08}
Jacob Lurie.
\newblock On the classification of topological field theories.
\newblock {\em Current Developments in Mathematics}, 2008(1):129--280, 2008.

\bibitem[Lur09]{Lur09}
Jacob Lurie.
\newblock {\em Higher Topos Theory (AM-170)}.
\newblock Princeton University Press, December 2009.

\bibitem[Lur17]{Lur17}
Jacob Lurie.
\newblock Higher algebra.
\newblock \url{https://www.math.ias.edu/~lurie/papers/HA.pdf}, September 2017.

\bibitem[Lur18]{Lur18}
Jacob Lurie.
\newblock Kerodon.
\newblock \url{https://kerodon.net}, 2018.

\bibitem[May72]{May72}
J.~P. May.
\newblock {\em The Geometry of Iterated Loop Spaces}.
\newblock Lecture Notes in Mathematics. Springer Berlin Heidelberg, 1972.

\bibitem[ML78]{ML78}
Saunders Mac~Lane.
\newblock {\em Categories for the Working Mathematician}.
\newblock Graduate Texts in Mathematics. Springer New York, 1978.

\bibitem[MZ08]{MZ08}
Mihaly Makkai and Marek Zawadowski.
\newblock The category of 3-computads is not cartesian closed.
\newblock {\em Journal of Pure and Applied Algebra}, 212(11):2543--2546,
  November 2008.

\bibitem[Pow90]{Pow90}
A.J Power.
\newblock A 2-categorical pasting theorem.
\newblock {\em Journal of Algebra}, 129(2):439--445, March 1990.

\bibitem[Pow91]{Pow91}
A.~J. Power.
\newblock An n-categorical pasting theorem.
\newblock In {\em Category Theory}, pages 326--358. Springer Berlin Heidelberg,
  1991.

\bibitem[Rap17]{Rap17}
George Raptis.
\newblock On {S}erre microfibrations and a lemma of {M}. {W}eiss.
\newblock {\em Glasgow Mathematical Journal}, 59(3):649--657, March 2017.

\bibitem[Rez00]{Rez00}
Charles Rezk.
\newblock A model for the homotopy theory of homotopy theory.
\newblock {\em Transactions of the American Mathematical Society},
  353(3):973--1007, June 2000.

\bibitem[Rez10]{Rez10}
Charles Rezk.
\newblock A cartesian presentation of weak {$n$}-categories.
\newblock {\em Geometry \& Topology}, 14(1):521--571, January 2010.

\bibitem[Rie99]{Rie99}
Konstanze Rietsch.
\newblock An algebraic cell decomposition of the nonnegative part of a flag
  variety.
\newblock {\em Journal of Algebra}, 213(1):144--154, March 1999.

\bibitem[RS72]{RS72}
Colin~P. Rourke and Brian~J. Sanderson.
\newblock {\em Introduction to Piecewise-Linear Topology}.
\newblock Springer Berlin Heidelberg, 1972.

\bibitem[RV19]{RV19}
David Reutter and Jamie Vicary.
\newblock High-level methods for homotopy construction in associative
  n-categories.
\newblock In {\em 2019 34th Annual ACM/IEEE Symposium on Logic in Computer
  Science (LICS)}, pages 1--13. IEEE, June 2019.

\bibitem[Seg68]{Seg68}
Graeme Segal.
\newblock Classifying spaces and spectral sequences.
\newblock {\em Publications Math{\'{e}}matiques de l'IH{\'{E}}S}, 34:105--112,
  January 1968.

\bibitem[Seg74]{Seg74}
Graeme Segal.
\newblock Categories and cohomology theories.
\newblock {\em Topology}, 13(3):293--312, September 1974.

\bibitem[Sie72]{Sie72}
L.~C. Siebenmann.
\newblock Deformation of homeomorphisms on stratified sets.
\newblock {\em Commentarii Mathematici Helvetici}, 47(1):123--163, December
  1972.

\bibitem[Sim98]{Sim98}
Carlos Simpson.
\newblock Homotopy types of strict 3-groupoids.
\newblock arXiv:math/9810059, 1998.

\bibitem[Sim11]{Sim11}
Carlos Simpson.
\newblock {\em Homotopy Theory of Higher Categories: From {S}egal Categories to
  \emph{n}-Categories and Beyond}.
\newblock Cambridge University Press, October 2011.

\bibitem[Ste93]{Ste93}
Richard Steiner.
\newblock The algebra of directed complexes.
\newblock {\em Applied Categorical Structures}, 1(3):247--284, 1993.

\bibitem[Ste04]{Ste04}
Richard Steiner.
\newblock Omega-categories and chain complexes.
\newblock {\em Homology, Homotopy and Applications}, 6(1):175--200, 2004.

\bibitem[Str76]{Str76}
Ross Street.
\newblock Limits indexed by category-valued 2-functors.
\newblock {\em Journal of Pure and Applied Algebra}, 8(2):149--181, June 1976.

\bibitem[Str87]{Str87}
Ross Street.
\newblock The algebra of oriented simplexes.
\newblock {\em Journal of Pure and Applied Algebra}, 49(3):283--335, December
  1987.

\bibitem[Str91]{Str91}
Ross Street.
\newblock Parity complexes.
\newblock {\em Cahiers de Topologie et G{\'e}om{\'e}trie Diff{\'e}rentielle
  Cat{\'e}goriques}, 32(4):315--343, 1991.

\bibitem[Tam99]{Tam99}
Zouhair Tamsamani.
\newblock Sur des notions de n---categorie et n---groupoide non strictes via
  des ensembles multi-simpliciaux (on the notions of a nonstrict n--category
  and n--groupoid via multisimplicial sets).
\newblock {\em K-Theory}, 16(1):51--99, January 1999.

\bibitem[To{\"{e}}05]{Toë05}
Bertrand To{\"{e}}n.
\newblock Vers une axiomatisation de la th{\'{e}}orie des cat{\'{e}}gories
  sup{\'{e}}rieures.
\newblock {\em K-Theory}, 34(3):233--263, March 2005.

\bibitem[Ver04]{Ver04}
Dominic Verity.
\newblock Complicial sets.
\newblock arXiv:math/0410412, 2004.

\bibitem[Ver08]{Ver08}
D.~R.~B. Verity.
\newblock Weak complicial sets {I}. {B}asic homotopy theory.
\newblock {\em Advances in Mathematics}, 219(4):1081--1149, November 2008.

\bibitem[Web07]{Web07}
Mark Weber.
\newblock Familial 2-functors and parametric right adjoints.
\newblock {\em Theory and Applications of Categories}, 18:665--732, 2007.

\bibitem[Wei05]{Wei05}
Michael Weiss.
\newblock What does the classifying space of a category classify?
\newblock {\em Homology, Homotopy and Applications}, 7(1):185--195, 2005.

\end{thebibliography}
\end{document}